\documentclass{article}
\pdfoutput=1	%
\usepackage{fullpage}	%
\usepackage[breaklinks,hidelinks]{hyperref}
\hypersetup{
  pdftitle={Grounded Arithmetic Coexists with Classical Sets and Dependent Types:
		One System from Priced Extensions},
  pdfauthor={Bryan Ford}}

\usepackage{amsmath}
\usepackage{amssymb}
\usepackage{amsthm}
\usepackage{booktabs}
\usepackage{longtable}	%
\usepackage{tabularx}
\usepackage{array}
\usepackage{ragged2e}

\usepackage{tikz}	%
\usetikzlibrary{positioning,fit,backgrounds}

\usepackage{times}
\usepackage{xspace}
\usepackage{cite}		%
\usepackage{bussproofs}
\usepackage{stmaryrd}
\usepackage[noabbrev,capitalize]{cleveref}
\usepackage{thmtools}
\usepackage{xstring}
\usepackage{graphicx}
\usepackage{subcaption}
\usepackage{nicematrix}		%
\usepackage{longtable}
\usepackage{pifont}

\usepackage{isabelle}
\usepackage{isabellesym}
\usepackage{pdfpages}
\usepackage{ragged2e}
\newcommand{\SNIPTEXT}[1]{#1} %
\newcommand{\SNIP}[2]{\expandafter\newcommand\csname snippet--#1\endcsname{#2}}
\SNIP{Hybrids-Paper-Statements:theory:Hybrids-Paper-Statements-0}{%
\isakeywordONE{theory}\isamarkupfalse%
\ Hybrids{\isacharunderscore}{\kern0pt}Paper{\isacharunderscore}{\kern0pt}Statements\isanewline%
}%
\SNIP{Hybrids-Paper-Statements:theory:Hybrids-Paper-Statements-1}{%
\ \ \isakeywordTWO{imports}\isanewline%
}%
\SNIP{Hybrids-Paper-Statements:theory:Hybrids-Paper-Statements-2}{%
\ \ \ \ {\isachardoublequoteopen}GZF{\isachardot}{\kern0pt}GZF{\isacharunderscore}{\kern0pt}Calc{\isachardoublequoteclose}\ {\isachardoublequoteopen}GZF{\isachardot}{\kern0pt}GZF{\isacharunderscore}{\kern0pt}Sanity{\isachardoublequoteclose}\ {\isachardoublequoteopen}GZF{\isachardot}{\kern0pt}GZF{\isacharunderscore}{\kern0pt}Embed{\isacharunderscore}{\kern0pt}Systems{\isachardoublequoteclose}\ {\isachardoublequoteopen}GZF{\isachardot}{\kern0pt}GZF{\isacharunderscore}{\kern0pt}Embed{\isacharunderscore}{\kern0pt}Variants{\isachardoublequoteclose}\ {\isachardoublequoteopen}GZF{\isacharunderscore}{\kern0pt}RE{\isachardot}{\kern0pt}GZRE{\isacharunderscore}{\kern0pt}Equiv{\isachardoublequoteclose}\isanewline%
}%
\SNIP{Hybrids-Paper-Statements:theory:Hybrids-Paper-Statements-3}{%
\ \ \ \ {\isachardoublequoteopen}GZF{\isacharunderscore}{\kern0pt}RE{\isachardot}{\kern0pt}GZRE{\isacharunderscore}{\kern0pt}RE{\isachardoublequoteclose}\ {\isachardoublequoteopen}GZF{\isacharunderscore}{\kern0pt}Hilbert{\isachardot}{\kern0pt}GXH{\isacharunderscore}{\kern0pt}Sim{\isachardoublequoteclose}\ {\isachardoublequoteopen}GZF{\isacharunderscore}{\kern0pt}TC{\isacharunderscore}{\kern0pt}Hilbert{\isachardot}{\kern0pt}GXTH{\isacharunderscore}{\kern0pt}Transfer{\isachardoublequoteclose}\ {\isachardoublequoteopen}GZF{\isacharunderscore}{\kern0pt}Sem{\isachardot}{\kern0pt}GZS{\isacharunderscore}{\kern0pt}Hyp{\isachardoublequoteclose}\isanewline%
}%
\SNIP{Hybrids-Paper-Statements:theory:Hybrids-Paper-Statements-4}{%
\ \ \ \ {\isachardoublequoteopen}GZF{\isacharunderscore}{\kern0pt}Sem{\isachardot}{\kern0pt}GZS{\isacharunderscore}{\kern0pt}Bundle{\isachardoublequoteclose}\ {\isachardoublequoteopen}GZF{\isacharunderscore}{\kern0pt}Sem{\isachardot}{\kern0pt}GZS{\isacharunderscore}{\kern0pt}Sound{\isachardoublequoteclose}\ {\isachardoublequoteopen}GZF{\isacharunderscore}{\kern0pt}Sem{\isachardot}{\kern0pt}GZS{\isacharunderscore}{\kern0pt}Arith{\isachardoublequoteclose}\ {\isachardoublequoteopen}GZF{\isacharunderscore}{\kern0pt}ClassM{\isachardot}{\kern0pt}GZCM{\isacharunderscore}{\kern0pt}Tier{\isadigit{2}}{\isachardoublequoteclose}\isanewline%
}%
\SNIP{Hybrids-Paper-Statements:theory:Hybrids-Paper-Statements-5}{%
\ \ \ \ {\isachardoublequoteopen}GZF{\isacharunderscore}{\kern0pt}ClassM{\isachardot}{\kern0pt}GZCM{\isacharunderscore}{\kern0pt}Tier{\isadigit{1}}{\isachardoublequoteclose}\ {\isachardoublequoteopen}GZF{\isacharunderscore}{\kern0pt}ClassM{\isachardot}{\kern0pt}GZCM{\isacharunderscore}{\kern0pt}Inst{\isachardoublequoteclose}\ {\isachardoublequoteopen}GZF{\isacharunderscore}{\kern0pt}HFM{\isachardot}{\kern0pt}HFM{\isacharunderscore}{\kern0pt}Nat{\isachardoublequoteclose}\ {\isachardoublequoteopen}GZF{\isacharunderscore}{\kern0pt}HFM{\isachardot}{\kern0pt}HFM{\isacharunderscore}{\kern0pt}Con{\isachardoublequoteclose}\isanewline%
}%
\SNIP{Hybrids-Paper-Statements:theory:Hybrids-Paper-Statements-6}{%
\ \ \ \ {\isachardoublequoteopen}GZF{\isacharunderscore}{\kern0pt}Sat{\isachardot}{\kern0pt}SAT{\isacharunderscore}{\kern0pt}Tarski{\isachardoublequoteclose}\ {\isachardoublequoteopen}GZF{\isacharunderscore}{\kern0pt}Sat{\isachardot}{\kern0pt}SAT{\isacharunderscore}{\kern0pt}ZFTot{\isachardoublequoteclose}\ {\isachardoublequoteopen}GZF{\isacharunderscore}{\kern0pt}TC{\isadigit{2}}{\isachardot}{\kern0pt}TC{\isacharunderscore}{\kern0pt}Main{\isachardoublequoteclose}\ {\isachardoublequoteopen}GZF{\isacharunderscore}{\kern0pt}TC{\isadigit{3}}{\isachardot}{\kern0pt}TU{\isacharunderscore}{\kern0pt}Main{\isachardoublequoteclose}\isanewline%
}%
\SNIP{Hybrids-Paper-Statements:theory:Hybrids-Paper-Statements-7}{%
\ \ \ \ {\isachardoublequoteopen}GZF{\isacharunderscore}{\kern0pt}ConZF{\isacharunderscore}{\kern0pt}Exact{\isachardot}{\kern0pt}CX{\isacharunderscore}{\kern0pt}Strict{\isachardoublequoteclose}\ {\isachardoublequoteopen}GZF{\isacharunderscore}{\kern0pt}ConZF{\isacharunderscore}{\kern0pt}Exact{\isachardot}{\kern0pt}CX{\isacharunderscore}{\kern0pt}ComplS{\isachardoublequoteclose}\ {\isachardoublequoteopen}GZF{\isacharunderscore}{\kern0pt}ConZF{\isacharunderscore}{\kern0pt}Exact{\isachardot}{\kern0pt}CX{\isacharunderscore}{\kern0pt}ExactS{\isachardoublequoteclose}\isanewline%
}%
\SNIP{Hybrids-Paper-Statements:theory:Hybrids-Paper-Statements-8}{%
\ \ \ \ {\isachardoublequoteopen}GML{\isacharunderscore}{\kern0pt}Sets{\isachardot}{\kern0pt}GML{\isacharunderscore}{\kern0pt}EqMor{\isachardoublequoteclose}\ {\isachardoublequoteopen}GML{\isacharunderscore}{\kern0pt}Sets{\isachardot}{\kern0pt}GML{\isacharunderscore}{\kern0pt}Pres{\isachardoublequoteclose}\ {\isachardoublequoteopen}GML{\isacharunderscore}{\kern0pt}Sets{\isachardot}{\kern0pt}GML{\isacharunderscore}{\kern0pt}Con{\isachardoublequoteclose}\ {\isachardoublequoteopen}GML{\isacharunderscore}{\kern0pt}Univ{\isachardot}{\kern0pt}GMU{\isacharunderscore}{\kern0pt}Con{\isachardoublequoteclose}\ {\isachardoublequoteopen}GML{\isacharunderscore}{\kern0pt}Univ{\isachardot}{\kern0pt}GMU{\isacharunderscore}{\kern0pt}Ex{\isachardoublequoteclose}\isanewline%
}%
\SNIP{Hybrids-Paper-Statements:theory:Hybrids-Paper-Statements-9}{%
\ \ \ \ {\isachardoublequoteopen}GML{\isacharunderscore}{\kern0pt}Smith{\isachardot}{\kern0pt}GMS{\isacharunderscore}{\kern0pt}Inst{\isachardoublequoteclose}\ {\isachardoublequoteopen}GML{\isacharunderscore}{\kern0pt}Smith{\isachardot}{\kern0pt}GMS{\isacharunderscore}{\kern0pt}Main{\isachardoublequoteclose}\ {\isachardoublequoteopen}GML{\isacharunderscore}{\kern0pt}Smith{\isachardot}{\kern0pt}GMS{\isacharunderscore}{\kern0pt}ARound{\isachardoublequoteclose}\ {\isachardoublequoteopen}GML{\isacharunderscore}{\kern0pt}Codes{\isachardot}{\kern0pt}GMK{\isacharunderscore}{\kern0pt}Host{\isachardoublequoteclose}\isanewline%
}%
\SNIP{Hybrids-Paper-Statements:theory:Hybrids-Paper-Statements-10}{%
\ \ \ \ {\isachardoublequoteopen}GML{\isacharunderscore}{\kern0pt}Codes{\isachardot}{\kern0pt}GMK{\isacharunderscore}{\kern0pt}Guard{\isachardoublequoteclose}\ {\isachardoublequoteopen}GML{\isacharunderscore}{\kern0pt}Codes{\isachardot}{\kern0pt}GMK{\isacharunderscore}{\kern0pt}Inst{\isachardoublequoteclose}\ {\isachardoublequoteopen}GML{\isacharunderscore}{\kern0pt}Codes{\isachardot}{\kern0pt}GMK{\isacharunderscore}{\kern0pt}Main{\isachardoublequoteclose}\ {\isachardoublequoteopen}GML{\isacharunderscore}{\kern0pt}Codes{\isacharunderscore}{\kern0pt}ATI{\isachardot}{\kern0pt}GMA{\isacharunderscore}{\kern0pt}Host{\isachardoublequoteclose}\isanewline%
}%
\SNIP{Hybrids-Paper-Statements:theory:Hybrids-Paper-Statements-11}{%
\ \ \ \ {\isachardoublequoteopen}GML{\isacharunderscore}{\kern0pt}Codes{\isacharunderscore}{\kern0pt}ATI{\isachardot}{\kern0pt}GMA{\isacharunderscore}{\kern0pt}Main{\isachardoublequoteclose}\ {\isachardoublequoteopen}GML{\isacharunderscore}{\kern0pt}Codes{\isacharunderscore}{\kern0pt}ATI{\isachardot}{\kern0pt}GMA{\isacharunderscore}{\kern0pt}Ex{\isachardoublequoteclose}\ {\isachardoublequoteopen}GML{\isacharunderscore}{\kern0pt}PG{\isachardot}{\kern0pt}GPG{\isacharunderscore}{\kern0pt}HF{\isachardoublequoteclose}\ {\isachardoublequoteopen}GML{\isacharunderscore}{\kern0pt}PG{\isachardot}{\kern0pt}GPG{\isacharunderscore}{\kern0pt}Curry{\isachardoublequoteclose}\ {\isachardoublequoteopen}GML{\isacharunderscore}{\kern0pt}PG{\isachardot}{\kern0pt}GPG{\isacharunderscore}{\kern0pt}Val{\isachardoublequoteclose}\isanewline%
}%
\SNIP{Hybrids-Paper-Statements:theory:Hybrids-Paper-Statements-12}{%
\ \ \ \ {\isachardoublequoteopen}GML{\isacharunderscore}{\kern0pt}PG{\isachardot}{\kern0pt}GPG{\isacharunderscore}{\kern0pt}Controls{\isachardoublequoteclose}\ {\isachardoublequoteopen}GML{\isacharunderscore}{\kern0pt}PG{\isachardot}{\kern0pt}GPG{\isacharunderscore}{\kern0pt}Inf{\isachardoublequoteclose}\ {\isachardoublequoteopen}GML{\isacharunderscore}{\kern0pt}PG{\isachardot}{\kern0pt}GPG{\isacharunderscore}{\kern0pt}HFInt{\isachardoublequoteclose}\ {\isachardoublequoteopen}GML{\isacharunderscore}{\kern0pt}Sets{\isachardot}{\kern0pt}GML{\isacharunderscore}{\kern0pt}Phi{\isachardoublequoteclose}\ {\isachardoublequoteopen}GML{\isacharunderscore}{\kern0pt}Smith{\isachardot}{\kern0pt}GMS{\isacharunderscore}{\kern0pt}Phi{\isachardoublequoteclose}\isanewline%
}%
\SNIP{Hybrids-Paper-Statements:theory:Hybrids-Paper-Statements-13}{%
\ \ \ \ {\isachardoublequoteopen}GML{\isacharunderscore}{\kern0pt}Codes{\isachardot}{\kern0pt}GMK{\isacharunderscore}{\kern0pt}Tot{\isachardoublequoteclose}\ {\isachardoublequoteopen}GML{\isacharunderscore}{\kern0pt}TM{\isachardot}{\kern0pt}GTM{\isacharunderscore}{\kern0pt}Sim{\isachardoublequoteclose}\ {\isachardoublequoteopen}GML{\isacharunderscore}{\kern0pt}TM{\isachardot}{\kern0pt}GTM{\isacharunderscore}{\kern0pt}Strict{\isachardoublequoteclose}\ {\isachardoublequoteopen}PG{\isacharunderscore}{\kern0pt}Frontier{\isachardot}{\kern0pt}PGF{\isacharunderscore}{\kern0pt}HC{\isachardoublequoteclose}\isanewline%
}%
\SNIP{Hybrids-Paper-Statements:theory:Hybrids-Paper-Statements-14}{%
\ \ \ \ {\isachardoublequoteopen}PG{\isacharunderscore}{\kern0pt}Frontier{\isachardot}{\kern0pt}PGF{\isacharunderscore}{\kern0pt}Adopt{\isachardoublequoteclose}\ {\isachardoublequoteopen}PG{\isacharunderscore}{\kern0pt}Frontier{\isachardot}{\kern0pt}PGF{\isacharunderscore}{\kern0pt}AdoptI{\isachardoublequoteclose}\ {\isachardoublequoteopen}RGA{\isacharunderscore}{\kern0pt}Adopt{\isachardot}{\kern0pt}Adopt{\isacharunderscore}{\kern0pt}RGA{\isachardoublequoteclose}\ {\isachardoublequoteopen}IGA{\isacharunderscore}{\kern0pt}Adopt{\isachardot}{\kern0pt}Adopt{\isacharunderscore}{\kern0pt}IGA{\isachardoublequoteclose}\isanewline%
}%
\SNIP{Hybrids-Paper-Statements:theory:Hybrids-Paper-Statements-15}{%
\ \ \ \ {\isachardoublequoteopen}PG{\isacharunderscore}{\kern0pt}Extract{\isachardot}{\kern0pt}Extract{\isacharunderscore}{\kern0pt}S{\isadigit{2}}{\isachardoublequoteclose}\ {\isachardoublequoteopen}RGA{\isacharunderscore}{\kern0pt}SRI{\isachardot}{\kern0pt}RK{\isacharunderscore}{\kern0pt}Sound{\isachardoublequoteclose}\ {\isachardoublequoteopen}RGA{\isacharunderscore}{\kern0pt}SRI{\isachardot}{\kern0pt}RK{\isacharunderscore}{\kern0pt}Clause{\isachardoublequoteclose}\ {\isachardoublequoteopen}RGA{\isacharunderscore}{\kern0pt}SRI{\isachardot}{\kern0pt}RK{\isacharunderscore}{\kern0pt}Bridge{\isachardoublequoteclose}\isanewline%
}%
\SNIP{Hybrids-Paper-Statements:theory:Hybrids-Paper-Statements-16}{%
\ \ \ \ {\isachardoublequoteopen}RGA{\isacharunderscore}{\kern0pt}SRI{\isachardot}{\kern0pt}RK{\isacharunderscore}{\kern0pt}Check{\isadigit{2}}{\isachardoublequoteclose}\ {\isachardoublequoteopen}RGA{\isacharunderscore}{\kern0pt}SRI{\isachardot}{\kern0pt}RK{\isacharunderscore}{\kern0pt}Check{\isadigit{3}}{\isachardoublequoteclose}\ {\isachardoublequoteopen}RGA{\isacharunderscore}{\kern0pt}SRI{\isachardot}{\kern0pt}RK{\isacharunderscore}{\kern0pt}Compl{\isachardoublequoteclose}\ {\isachardoublequoteopen}GML{\isacharunderscore}{\kern0pt}Codes{\isachardot}{\kern0pt}GMK{\isacharunderscore}{\kern0pt}Imp{\isachardoublequoteclose}\ {\isachardoublequoteopen}GML{\isacharunderscore}{\kern0pt}SRI{\isachardot}{\kern0pt}GRK{\isacharunderscore}{\kern0pt}Tab{\isachardoublequoteclose}\isanewline%
}%
\SNIP{Hybrids-Paper-Statements:theory:Hybrids-Paper-Statements-17}{%
\ \ \ \ {\isachardoublequoteopen}GML{\isacharunderscore}{\kern0pt}SRI{\isachardot}{\kern0pt}GRK{\isacharunderscore}{\kern0pt}Inst{\isachardoublequoteclose}\ {\isachardoublequoteopen}GML{\isacharunderscore}{\kern0pt}SRI{\isachardot}{\kern0pt}GRK{\isacharunderscore}{\kern0pt}Val{\isachardoublequoteclose}\ {\isachardoublequoteopen}GML{\isacharunderscore}{\kern0pt}SRI{\isachardot}{\kern0pt}GRK{\isacharunderscore}{\kern0pt}Curry{\isachardoublequoteclose}\ {\isachardoublequoteopen}GML{\isacharunderscore}{\kern0pt}SRI{\isachardot}{\kern0pt}GRK{\isacharunderscore}{\kern0pt}Ex{\isachardoublequoteclose}\ {\isachardoublequoteopen}GML{\isacharunderscore}{\kern0pt}SRI{\isacharunderscore}{\kern0pt}RE{\isachardot}{\kern0pt}RKR{\isacharunderscore}{\kern0pt}Kit{\isachardoublequoteclose}\isanewline%
}%
\SNIP{Hybrids-Paper-Statements:theory:Hybrids-Paper-Statements-18}{%
\ \ \ \ {\isachardoublequoteopen}GML{\isacharunderscore}{\kern0pt}SRI{\isacharunderscore}{\kern0pt}RE{\isachardot}{\kern0pt}RKR{\isacharunderscore}{\kern0pt}RE{\isachardoublequoteclose}\ {\isachardoublequoteopen}GML{\isacharunderscore}{\kern0pt}SRI{\isacharunderscore}{\kern0pt}RE{\isachardot}{\kern0pt}RKU{\isacharunderscore}{\kern0pt}PR{\isachardoublequoteclose}\ {\isachardoublequoteopen}GML{\isacharunderscore}{\kern0pt}SRI{\isacharunderscore}{\kern0pt}RE{\isachardot}{\kern0pt}RKU{\isacharunderscore}{\kern0pt}Main{\isachardoublequoteclose}\ {\isachardoublequoteopen}GML{\isacharunderscore}{\kern0pt}SRI{\isacharunderscore}{\kern0pt}RE{\isachardot}{\kern0pt}RKR{\isacharunderscore}{\kern0pt}Undec{\isachardoublequoteclose}\isanewline%
}%
\SNIP{Hybrids-Paper-Statements:theory:Hybrids-Paper-Statements-19}{%
\ \ \ \ {\isachardoublequoteopen}GML{\isacharunderscore}{\kern0pt}SRI{\isacharunderscore}{\kern0pt}RE{\isachardot}{\kern0pt}RKG{\isacharunderscore}{\kern0pt}Tab{\isachardoublequoteclose}\ {\isachardoublequoteopen}GML{\isacharunderscore}{\kern0pt}SRI{\isacharunderscore}{\kern0pt}RE{\isachardot}{\kern0pt}RKU{\isacharunderscore}{\kern0pt}Read{\isachardoublequoteclose}\ {\isachardoublequoteopen}GML{\isacharunderscore}{\kern0pt}SRI{\isachardot}{\kern0pt}GRK{\isacharunderscore}{\kern0pt}Tot{\isachardoublequoteclose}\ {\isachardoublequoteopen}RGA{\isachardot}{\kern0pt}RGA{\isacharunderscore}{\kern0pt}Rosser{\isacharunderscore}{\kern0pt}Sep{\isachardoublequoteclose}\isanewline%
}%
\SNIP{Hybrids-Paper-Statements:theory:Hybrids-Paper-Statements-20}{%
\ \ \ \ {\isachardoublequoteopen}GML{\isacharunderscore}{\kern0pt}SRI{\isacharunderscore}{\kern0pt}RE{\isachardot}{\kern0pt}RKR{\isacharunderscore}{\kern0pt}Rosser{\isachardoublequoteclose}\ {\isachardoublequoteopen}RGA{\isacharunderscore}{\kern0pt}SRI{\isachardot}{\kern0pt}RK{\isacharunderscore}{\kern0pt}Compat{\isachardoublequoteclose}\ {\isachardoublequoteopen}RGA{\isacharunderscore}{\kern0pt}SRI{\isachardot}{\kern0pt}RK{\isacharunderscore}{\kern0pt}Union{\isachardoublequoteclose}\ {\isachardoublequoteopen}GTG{\isachardot}{\kern0pt}GTG{\isacharunderscore}{\kern0pt}Ent{\isachardoublequoteclose}\ {\isachardoublequoteopen}GTG{\isachardot}{\kern0pt}GTG{\isacharunderscore}{\kern0pt}Sem{\isachardoublequoteclose}\isanewline%
}%
\SNIP{Hybrids-Paper-Statements:theory:Hybrids-Paper-Statements-21}{%
\ \ \ \ {\isachardoublequoteopen}GTG{\isachardot}{\kern0pt}GTG{\isacharunderscore}{\kern0pt}RelSyn{\isachardoublequoteclose}\ {\isachardoublequoteopen}GTG{\isachardot}{\kern0pt}GTG{\isacharunderscore}{\kern0pt}RelDec{\isachardoublequoteclose}\ {\isachardoublequoteopen}GTG{\isachardot}{\kern0pt}GTG{\isacharunderscore}{\kern0pt}RelAbs{\isachardoublequoteclose}\ {\isachardoublequoteopen}GTG{\isachardot}{\kern0pt}GTG{\isacharunderscore}{\kern0pt}RelRep{\isachardoublequoteclose}\ {\isachardoublequoteopen}GTG{\isachardot}{\kern0pt}GTG{\isacharunderscore}{\kern0pt}RelDown{\isachardoublequoteclose}\isanewline%
}%
\SNIP{Hybrids-Paper-Statements:theory:Hybrids-Paper-Statements-22}{%
\ \ \ \ {\isachardoublequoteopen}GTG{\isachardot}{\kern0pt}GTG{\isacharunderscore}{\kern0pt}RelTow{\isachardoublequoteclose}\ {\isachardoublequoteopen}GTG{\isachardot}{\kern0pt}GTG{\isacharunderscore}{\kern0pt}HF{\isachardoublequoteclose}\ {\isachardoublequoteopen}GTG{\isachardot}{\kern0pt}GTG{\isacharunderscore}{\kern0pt}HFZero{\isachardoublequoteclose}\ {\isachardoublequoteopen}GTG{\isachardot}{\kern0pt}GTG{\isacharunderscore}{\kern0pt}RelAC{\isachardoublequoteclose}\ {\isachardoublequoteopen}GTG{\isachardot}{\kern0pt}GTG{\isacharunderscore}{\kern0pt}RelACSem{\isachardoublequoteclose}\ {\isachardoublequoteopen}GTG{\isacharunderscore}{\kern0pt}Con{\isachardot}{\kern0pt}GTGC{\isacharunderscore}{\kern0pt}Con{\isachardoublequoteclose}\isanewline%
}%
\SNIP{Hybrids-Paper-Statements:theory:Hybrids-Paper-Statements-23}{%
\ \ \ \ {\isachardoublequoteopen}GTG{\isacharunderscore}{\kern0pt}Con{\isachardot}{\kern0pt}GTGC{\isacharunderscore}{\kern0pt}Compl{\isachardoublequoteclose}\ {\isachardoublequoteopen}GMT{\isacharunderscore}{\kern0pt}Sets{\isachardot}{\kern0pt}GMT{\isacharunderscore}{\kern0pt}Syntax{\isachardoublequoteclose}\ {\isachardoublequoteopen}GMT{\isacharunderscore}{\kern0pt}Sets{\isachardot}{\kern0pt}GMT{\isacharunderscore}{\kern0pt}Bound{\isachardoublequoteclose}\ {\isachardoublequoteopen}GMT{\isacharunderscore}{\kern0pt}Sets{\isachardot}{\kern0pt}GMT{\isacharunderscore}{\kern0pt}Emb{\isachardoublequoteclose}\isanewline%
}%
\SNIP{Hybrids-Paper-Statements:theory:Hybrids-Paper-Statements-24}{%
\ \ \ \ {\isachardoublequoteopen}GMT{\isacharunderscore}{\kern0pt}Sets{\isachardot}{\kern0pt}GMT{\isacharunderscore}{\kern0pt}Con{\isachardoublequoteclose}\ {\isachardoublequoteopen}GMT{\isacharunderscore}{\kern0pt}Sets{\isachardot}{\kern0pt}GMT{\isacharunderscore}{\kern0pt}Zero{\isachardoublequoteclose}\ {\isachardoublequoteopen}GMT{\isacharunderscore}{\kern0pt}Sets{\isachardot}{\kern0pt}GMT{\isacharunderscore}{\kern0pt}NoSelf{\isachardoublequoteclose}\ {\isachardoublequoteopen}GZF{\isacharunderscore}{\kern0pt}SatAx{\isachardot}{\kern0pt}SATX{\isacharunderscore}{\kern0pt}Clauses{\isachardoublequoteclose}\isanewline%
}%
\SNIP{Hybrids-Paper-Statements:theory:Hybrids-Paper-Statements-25}{%
\ \ \ \ {\isachardoublequoteopen}SIGA{\isacharunderscore}{\kern0pt}Meta{\isachardot}{\kern0pt}SGM{\isacharunderscore}{\kern0pt}PG{\isachardoublequoteclose}\ {\isachardoublequoteopen}SIGA{\isacharunderscore}{\kern0pt}Meta{\isacharunderscore}{\kern0pt}Host{\isadigit{0}}{\isachardot}{\kern0pt}SGM{\isacharunderscore}{\kern0pt}Host{\isadigit{0}}{\isachardoublequoteclose}\ {\isachardoublequoteopen}IGA{\isacharunderscore}{\kern0pt}PGSem{\isachardot}{\kern0pt}GSem{\isacharunderscore}{\kern0pt}IGA{\isachardoublequoteclose}\ {\isachardoublequoteopen}RGA{\isacharunderscore}{\kern0pt}SRI{\isachardot}{\kern0pt}RK{\isacharunderscore}{\kern0pt}CertOnly{\isachardoublequoteclose}\isanewline%
}%
\SNIP{Hybrids-Paper-Statements:theory:Hybrids-Paper-Statements-26}{%
\ \ \ \ {\isachardoublequoteopen}RGA{\isacharunderscore}{\kern0pt}SRI{\isachardot}{\kern0pt}RK{\isacharunderscore}{\kern0pt}CertFull{\isachardoublequoteclose}\ {\isachardoublequoteopen}Hybrids{\isacharunderscore}{\kern0pt}One{\isachardot}{\kern0pt}Hybrids{\isacharunderscore}{\kern0pt}One{\isachardoublequoteclose}\ {\isachardoublequoteopen}GML{\isacharunderscore}{\kern0pt}SRI{\isacharunderscore}{\kern0pt}Diag{\isachardot}{\kern0pt}GMD{\isacharunderscore}{\kern0pt}NotTot{\isachardoublequoteclose}\ {\isachardoublequoteopen}GML{\isacharunderscore}{\kern0pt}SRI{\isacharunderscore}{\kern0pt}Diag{\isachardot}{\kern0pt}GMD{\isacharunderscore}{\kern0pt}TM{\isachardoublequoteclose}\isanewline%
}%
\SNIP{Hybrids-Paper-Statements:theory:Hybrids-Paper-Statements-27}{%
\ \ \ \ {\isachardoublequoteopen}RGA{\isacharunderscore}{\kern0pt}FastGrow{\isachardot}{\kern0pt}FGW{\isacharunderscore}{\kern0pt}Class{\isachardoublequoteclose}\ {\isachardoublequoteopen}RGA{\isacharunderscore}{\kern0pt}FastGrow{\isachardot}{\kern0pt}FGW{\isacharunderscore}{\kern0pt}SysT{\isachardoublequoteclose}\ {\isachardoublequoteopen}PG{\isacharunderscore}{\kern0pt}Frontier{\isachardot}{\kern0pt}PGF{\isacharunderscore}{\kern0pt}EnumPG{\isachardoublequoteclose}\ {\isachardoublequoteopen}GML{\isacharunderscore}{\kern0pt}SRI{\isacharunderscore}{\kern0pt}Diag{\isachardot}{\kern0pt}GMD{\isacharunderscore}{\kern0pt}Code{\isachardoublequoteclose}\isanewline%
}%
\SNIP{Hybrids-Paper-Statements:theory:Hybrids-Paper-Statements-28}{%
\ \ \ \ {\isachardoublequoteopen}GML{\isacharunderscore}{\kern0pt}Codes{\isachardot}{\kern0pt}GMK{\isacharunderscore}{\kern0pt}Ex{\isachardoublequoteclose}\ {\isachardoublequoteopen}Hybrids{\isacharunderscore}{\kern0pt}ATI{\isachardot}{\kern0pt}HAT{\isacharunderscore}{\kern0pt}Cert{\isachardoublequoteclose}\ {\isachardoublequoteopen}Hybrids{\isacharunderscore}{\kern0pt}ATI{\isachardot}{\kern0pt}HAT{\isacharunderscore}{\kern0pt}Dec{\isachardoublequoteclose}\ {\isachardoublequoteopen}Hybrids{\isacharunderscore}{\kern0pt}ATI{\isachardot}{\kern0pt}HAT{\isacharunderscore}{\kern0pt}OGA{\isachardoublequoteclose}\isanewline%
}%
\SNIP{Hybrids-Paper-Statements:theory:Hybrids-Paper-Statements-29}{%
\ \ \ \ {\isachardoublequoteopen}RGA{\isachardot}{\kern0pt}RGA{\isacharunderscore}{\kern0pt}Paradox{\isachardoublequoteclose}\ {\isachardoublequoteopen}RGA{\isachardot}{\kern0pt}RGA{\isacharunderscore}{\kern0pt}Omega{\isacharunderscore}{\kern0pt}Gradient{\isachardoublequoteclose}\ {\isachardoublequoteopen}IGA{\isacharunderscore}{\kern0pt}PGSem{\isachardot}{\kern0pt}ATI{\isacharunderscore}{\kern0pt}NoCert{\isachardoublequoteclose}\ {\isachardoublequoteopen}RGA{\isacharunderscore}{\kern0pt}SRI{\isachardot}{\kern0pt}RK{\isacharunderscore}{\kern0pt}GuardEq{\isachardoublequoteclose}\isanewline%
}%
\SNIP{Hybrids-Paper-Statements:theory:Hybrids-Paper-Statements-30}{%
\ \ \ \ {\isachardoublequoteopen}GMT{\isacharunderscore}{\kern0pt}Sets{\isachardot}{\kern0pt}GMT{\isacharunderscore}{\kern0pt}Ex{\isachardoublequoteclose}\ {\isachardoublequoteopen}Hybrids{\isacharunderscore}{\kern0pt}Zermelo{\isachardot}{\kern0pt}ZQC{\isacharunderscore}{\kern0pt}Bridge{\isachardoublequoteclose}\isanewline%
}%
\SNIP{Hybrids-Paper-Statements:theory:Hybrids-Paper-Statements-31}{%
\isakeywordTWO{begin}%
\endisatagtheory
{\isafoldtheory}%
\isadelimtheory
\endisadelimtheory
\SNIPTEXT{\begin{isamarkuptext}%
A document-only theory: it proves nothing and defines nothing.  For each Isabelle name
  that the hybrids paper (\isa{doc{\isacharslash}{\kern0pt}hybrids}) shows, it has one \isa{thm} command naming
  the fact, followed by the fact's statement as Isabelle prints it (a \isa{thm} antiquotation in a
  \isa{text{\isacharunderscore}{\kern0pt}raw} block): a theorem by its name, a defined constant by its defining equation
  \isa{NAME{\isacharunderscore}{\kern0pt}def}, a locale by the assumptions it adds (\isa{NAME{\isacharunderscore}{\kern0pt}axioms{\isacharunderscore}{\kern0pt}def}) or, when it adds
  none, by its predicate (\isa{NAME{\isacharunderscore}{\kern0pt}def}).  The facts stand inside the context of the locale that
  states them.  The last section prints, for every fact stated in a locale, the same fact EXPORTED
  from the locale (the locale predicate, applied to the parameters, is a premise; inside the context
  the qualified name \isa{L{\isachardot}{\kern0pt}NAME} is the exported fact), after the locale predicates and the
  assumptions they add (\isa{L{\isacharunderscore}{\kern0pt}def}, \isa{L{\isacharunderscore}{\kern0pt}axioms{\isacharunderscore}{\kern0pt}def}) where they exist.  The
  conventions are those of \isa{Goedel{\isacharunderscore}{\kern0pt}Paper{\isacharunderscore}{\kern0pt}Statements}: the snippet of the fact \isa{NAME} is
  \isa{Hybrids{\isacharminus}{\kern0pt}Paper{\isacharminus}{\kern0pt}Statements{\isacharcolon}{\kern0pt}thm{\isacharcolon}{\kern0pt}NAME}, every underscore of \isa{NAME} written as a
  hyphen and the name cut at its first dot; its line 0 is the command and its line 1 the printed
  statement (a statement that Isabelle breaks over several lines continues in lines 2, 3, ...); the
  second, third, ... \isa{thm} command of the same name (a locale form, or a fact shown in two
  places) gets the suffix \isa{{\isacharplus}{\kern0pt}{\isadigit{1}}}, \isa{{\isacharplus}{\kern0pt}{\isadigit{2}}}, ... before the line number.  Until
  2026-11-21 these statements were printed by five sessions (the branches could not be loaded
  together while the operator datatype was declared inside the syntax locale).%
\end{isamarkuptext}}\isamarkuptrue%
\SNIPTEXT{\begin{isamarkuptext}%
The display (it proves and defines nothing): every constant of the syntax locale
  \isa{rga{\isacharunderscore}{\kern0pt}syntax} prints with the prefix \isa{rga{\isachardot}{\kern0pt}} (a name-space alias of the constant
  that Isabelle shows for it, which would otherwise carry the prefix of whichever global
  interpretation of the locale was loaded last); and \isa{hps{\isacharunderscore}{\kern0pt}prefer} lets the abbreviations of
  a section's own theories take precedence where two theories declare abbreviations of one term.%
\end{isamarkuptext}}\isamarkuptrue%
\isadelimML
\endisadelimML
\isatagML%
}%
\SNIP{Hybrids-Paper-Statements:setup:dc4d9e33030a4de3-0-0}{%
fn\ thy\ {\isacharequal}{\kern0pt}{\isachargreater}{\kern0pt}\isanewline\ \ let\isanewline\ \ \ \ val\ glob\ {\isacharequal}{\kern0pt}\ {\isacharhash}{\kern0pt}constants\ {\isacharparenleft}{\kern0pt}Consts{\isachardot}{\kern0pt}dest\ {\isacharparenleft}{\kern0pt}Sign{\isachardot}{\kern0pt}consts{\isacharunderscore}{\kern0pt}of\ thy{\isacharparenright}{\kern0pt}{\isacharparenright}{\kern0pt}\isanewline\ \ \ \ val\ gset\ {\isacharequal}{\kern0pt}\ Symtab{\isachardot}{\kern0pt}make{\isacharunderscore}{\kern0pt}set\ {\isacharparenleft}{\kern0pt}map\ {\isacharhash}{\kern0pt}{\isadigit{1}}\ glob{\isacharparenright}{\kern0pt}\isanewline\ \ \ \ val\ own\ {\isacharequal}{\kern0pt}\ glob\ {\isacharbar}{\kern0pt}{\isachargreater}{\kern0pt}\ maps\ {\isacharparenleft}{\kern0pt}fn\ {\isacharparenleft}{\kern0pt}c{\isacharcomma}{\kern0pt}\ {\isacharparenleft}{\kern0pt}T{\isacharcomma}{\kern0pt}\ {\isacharunderscore}{\kern0pt}{\isacharparenright}{\kern0pt}{\isacharparenright}{\kern0pt}\ {\isacharequal}{\kern0pt}{\isachargreater}{\kern0pt}\isanewline\ \ \ \ \ \ \ \ {\isacharparenleft}{\kern0pt}case\ rev\ {\isacharparenleft}{\kern0pt}Long{\isacharunderscore}{\kern0pt}Name{\isachardot}{\kern0pt}explode\ c{\isacharparenright}{\kern0pt}\ of\isanewline\ \ \ \ \ \ \ \ \ \ x\ {\isacharcolon}{\kern0pt}{\isacharcolon}{\kern0pt}\ {\isachardoublequote}{\kern0pt}rga{\isacharunderscore}{\kern0pt}syntax{\isachardoublequote}{\kern0pt}\ {\isacharcolon}{\kern0pt}{\isacharcolon}{\kern0pt}\ {\isacharunderscore}{\kern0pt}\ {\isacharequal}{\kern0pt}{\isachargreater}{\kern0pt}\ {\isacharbrackleft}{\kern0pt}{\isacharparenleft}{\kern0pt}x{\isacharcomma}{\kern0pt}\ Const\ {\isacharparenleft}{\kern0pt}c{\isacharcomma}{\kern0pt}\ T{\isacharparenright}{\kern0pt}{\isacharparenright}{\kern0pt}{\isacharbrackright}{\kern0pt}\isanewline\ \ \ \ \ \ \ \ {\isacharbar}{\kern0pt}\ {\isacharunderscore}{\kern0pt}\ {\isacharequal}{\kern0pt}{\isachargreater}{\kern0pt}\ {\isacharbrackleft}{\kern0pt}{\isacharbrackright}{\kern0pt}{\isacharparenright}{\kern0pt}{\isacharparenright}{\kern0pt}\isanewline\ \ \ \ val\ lctxt\ {\isacharequal}{\kern0pt}\ Named{\isacharunderscore}{\kern0pt}Target{\isachardot}{\kern0pt}init\ {\isacharbrackleft}{\kern0pt}{\isacharbrackright}{\kern0pt}\ \isactrllocale {\isasymopen}rga{\isacharunderscore}{\kern0pt}syntax{\isasymclose}\ thy\isanewline\ \ \ \ val\ local{\isacharunderscore}{\kern0pt}abbrevs\ {\isacharequal}{\kern0pt}\ {\isacharhash}{\kern0pt}constants\ {\isacharparenleft}{\kern0pt}Consts{\isachardot}{\kern0pt}dest\ {\isacharparenleft}{\kern0pt}Proof{\isacharunderscore}{\kern0pt}Context{\isachardot}{\kern0pt}consts{\isacharunderscore}{\kern0pt}of\ lctxt{\isacharparenright}{\kern0pt}{\isacharparenright}{\kern0pt}\isanewline\ \ \ \ \ \ {\isacharbar}{\kern0pt}{\isachargreater}{\kern0pt}\ filter{\isacharunderscore}{\kern0pt}out\ {\isacharparenleft}{\kern0pt}Symtab{\isachardot}{\kern0pt}defined\ gset\ o\ {\isacharhash}{\kern0pt}{\isadigit{1}}{\isacharparenright}{\kern0pt}\isanewline\ \ \ \ \ \ {\isacharbar}{\kern0pt}{\isachargreater}{\kern0pt}\ maps\ {\isacharparenleft}{\kern0pt}fn\ {\isacharparenleft}{\kern0pt}c{\isacharcomma}{\kern0pt}\ {\isacharparenleft}{\kern0pt}{\isacharunderscore}{\kern0pt}{\isacharcomma}{\kern0pt}\ r{\isacharparenright}{\kern0pt}{\isacharparenright}{\kern0pt}\ {\isacharequal}{\kern0pt}{\isachargreater}{\kern0pt}\ map\ {\isacharparenleft}{\kern0pt}pair\ {\isacharparenleft}{\kern0pt}Long{\isacharunderscore}{\kern0pt}Name{\isachardot}{\kern0pt}base{\isacharunderscore}{\kern0pt}name\ c{\isacharparenright}{\kern0pt}{\isacharparenright}{\kern0pt}\ {\isacharparenleft}{\kern0pt}the{\isacharunderscore}{\kern0pt}list\ r{\isacharparenright}{\kern0pt}{\isacharparenright}{\kern0pt}\isanewline\ \ \ \ val\ gctxt\ {\isacharequal}{\kern0pt}\ Proof{\isacharunderscore}{\kern0pt}Context{\isachardot}{\kern0pt}init{\isacharunderscore}{\kern0pt}global\ thy\isanewline\ \ \ \ fun\ shown\ {\isacharparenleft}{\kern0pt}x{\isacharcomma}{\kern0pt}\ t{\isacharparenright}{\kern0pt}\ {\isacharequal}{\kern0pt}\isanewline\ \ \ \ \ \ {\isacharparenleft}{\kern0pt}case\ Term{\isachardot}{\kern0pt}head{\isacharunderscore}{\kern0pt}of\ {\isacharparenleft}{\kern0pt}Proof{\isacharunderscore}{\kern0pt}Context{\isachardot}{\kern0pt}contract{\isacharunderscore}{\kern0pt}abbrevs\ gctxt\isanewline\ \ \ \ \ \ \ \ \ \ \ \ {\isacharparenleft}{\kern0pt}Proof{\isacharunderscore}{\kern0pt}Context{\isachardot}{\kern0pt}expand{\isacharunderscore}{\kern0pt}abbrevs\ lctxt\ t{\isacharparenright}{\kern0pt}{\isacharparenright}{\kern0pt}\ of\isanewline\ \ \ \ \ \ \ \ Const\ {\isacharparenleft}{\kern0pt}d{\isacharcomma}{\kern0pt}\ {\isacharunderscore}{\kern0pt}{\isacharparenright}{\kern0pt}\ {\isacharequal}{\kern0pt}{\isachargreater}{\kern0pt}\ if\ Long{\isacharunderscore}{\kern0pt}Name{\isachardot}{\kern0pt}base{\isacharunderscore}{\kern0pt}name\ d\ {\isacharequal}{\kern0pt}\ x\ then\ {\isacharbrackleft}{\kern0pt}d{\isacharbrackright}{\kern0pt}\ else\ {\isacharbrackleft}{\kern0pt}{\isacharbrackright}{\kern0pt}\isanewline\ \ \ \ \ \ {\isacharbar}{\kern0pt}\ {\isacharunderscore}{\kern0pt}\ {\isacharequal}{\kern0pt}{\isachargreater}{\kern0pt}\ {\isacharbrackleft}{\kern0pt}{\isacharbrackright}{\kern0pt}{\isacharparenright}{\kern0pt}\isanewline\ \ \ \ fun\ alias\ d\ thy\ {\isacharequal}{\kern0pt}\isanewline\ \ \ \ \ \ let\ val\ x\ {\isacharequal}{\kern0pt}\ Long{\isacharunderscore}{\kern0pt}Name{\isachardot}{\kern0pt}base{\isacharunderscore}{\kern0pt}name\ d\ in\isanewline\ \ \ \ \ \ \ \ if\ can\ {\isacharparenleft}{\kern0pt}Consts{\isachardot}{\kern0pt}the{\isacharunderscore}{\kern0pt}const{\isacharunderscore}{\kern0pt}type\ {\isacharparenleft}{\kern0pt}Sign{\isachardot}{\kern0pt}consts{\isacharunderscore}{\kern0pt}of\ thy{\isacharparenright}{\kern0pt}{\isacharparenright}{\kern0pt}\ {\isacharparenleft}{\kern0pt}Sign{\isachardot}{\kern0pt}intern{\isacharunderscore}{\kern0pt}const\ thy\ {\isacharparenleft}{\kern0pt}{\isachardoublequote}{\kern0pt}rga{\isachardot}{\kern0pt}{\isachardoublequote}{\kern0pt}\ {\isacharcircum}{\kern0pt}\ x{\isacharparenright}{\kern0pt}{\isacharparenright}{\kern0pt}\isanewline\ \ \ \ \ \ \ \ then\ thy\isanewline\ \ \ \ \ \ \ \ else\ Sign{\isachardot}{\kern0pt}const{\isacharunderscore}{\kern0pt}alias\ {\isacharparenleft}{\kern0pt}Binding{\isachardot}{\kern0pt}qualify\ true\ {\isachardoublequote}{\kern0pt}rga{\isachardoublequote}{\kern0pt}\ {\isacharparenleft}{\kern0pt}Binding{\isachardot}{\kern0pt}name\ x{\isacharparenright}{\kern0pt}{\isacharparenright}{\kern0pt}\ d\ thy\isanewline\ \ \ \ \ \ end\isanewline\ \ in\ fold\ alias\ {\isacharparenleft}{\kern0pt}distinct\ {\isacharparenleft}{\kern0pt}op\ {\isacharequal}{\kern0pt}{\isacharparenright}{\kern0pt}\ {\isacharparenleft}{\kern0pt}maps\ shown\ {\isacharparenleft}{\kern0pt}own\ {\isacharat}{\kern0pt}\ local{\isacharunderscore}{\kern0pt}abbrevs{\isacharparenright}{\kern0pt}{\isacharparenright}{\kern0pt}{\isacharparenright}{\kern0pt}\ thy\ end\isanewline%
}%
\SNIP{Hybrids-Paper-Statements:setup:dc4d9e33030a4de3-0}{%
\isakeywordONE{setup}\isamarkupfalse%
\ {\isacartoucheopen}fn\ thy\ {\isacharequal}{\kern0pt}{\isachargreater}{\kern0pt}\isanewline%
}%
\SNIP{Hybrids-Paper-Statements:setup:dc4d9e33030a4de3-1}{%
\ \ let\isanewline%
}%
\SNIP{Hybrids-Paper-Statements:setup:dc4d9e33030a4de3-2}{%
\ \ \ \ val\ glob\ {\isacharequal}{\kern0pt}\ {\isacharhash}{\kern0pt}constants\ {\isacharparenleft}{\kern0pt}Consts{\isachardot}{\kern0pt}dest\ {\isacharparenleft}{\kern0pt}Sign{\isachardot}{\kern0pt}consts{\isacharunderscore}{\kern0pt}of\ thy{\isacharparenright}{\kern0pt}{\isacharparenright}{\kern0pt}\isanewline%
}%
\SNIP{Hybrids-Paper-Statements:setup:dc4d9e33030a4de3-3}{%
\ \ \ \ val\ gset\ {\isacharequal}{\kern0pt}\ Symtab{\isachardot}{\kern0pt}make{\isacharunderscore}{\kern0pt}set\ {\isacharparenleft}{\kern0pt}map\ {\isacharhash}{\kern0pt}{\isadigit{1}}\ glob{\isacharparenright}{\kern0pt}\isanewline%
}%
\SNIP{Hybrids-Paper-Statements:setup:dc4d9e33030a4de3-4}{%
\ \ \ \ val\ own\ {\isacharequal}{\kern0pt}\ glob\ {\isacharbar}{\kern0pt}{\isachargreater}{\kern0pt}\ maps\ {\isacharparenleft}{\kern0pt}fn\ {\isacharparenleft}{\kern0pt}c{\isacharcomma}{\kern0pt}\ {\isacharparenleft}{\kern0pt}T{\isacharcomma}{\kern0pt}\ {\isacharunderscore}{\kern0pt}{\isacharparenright}{\kern0pt}{\isacharparenright}{\kern0pt}\ {\isacharequal}{\kern0pt}{\isachargreater}{\kern0pt}\isanewline%
}%
\SNIP{Hybrids-Paper-Statements:setup:dc4d9e33030a4de3-5}{%
\ \ \ \ \ \ \ \ {\isacharparenleft}{\kern0pt}case\ rev\ {\isacharparenleft}{\kern0pt}Long{\isacharunderscore}{\kern0pt}Name{\isachardot}{\kern0pt}explode\ c{\isacharparenright}{\kern0pt}\ of\isanewline%
}%
\SNIP{Hybrids-Paper-Statements:setup:dc4d9e33030a4de3-6}{%
\ \ \ \ \ \ \ \ \ \ x\ {\isacharcolon}{\kern0pt}{\isacharcolon}{\kern0pt}\ {\isachardoublequote}{\kern0pt}rga{\isacharunderscore}{\kern0pt}syntax{\isachardoublequote}{\kern0pt}\ {\isacharcolon}{\kern0pt}{\isacharcolon}{\kern0pt}\ {\isacharunderscore}{\kern0pt}\ {\isacharequal}{\kern0pt}{\isachargreater}{\kern0pt}\ {\isacharbrackleft}{\kern0pt}{\isacharparenleft}{\kern0pt}x{\isacharcomma}{\kern0pt}\ Const\ {\isacharparenleft}{\kern0pt}c{\isacharcomma}{\kern0pt}\ T{\isacharparenright}{\kern0pt}{\isacharparenright}{\kern0pt}{\isacharbrackright}{\kern0pt}\isanewline%
}%
\SNIP{Hybrids-Paper-Statements:setup:dc4d9e33030a4de3-7}{%
\ \ \ \ \ \ \ \ {\isacharbar}{\kern0pt}\ {\isacharunderscore}{\kern0pt}\ {\isacharequal}{\kern0pt}{\isachargreater}{\kern0pt}\ {\isacharbrackleft}{\kern0pt}{\isacharbrackright}{\kern0pt}{\isacharparenright}{\kern0pt}{\isacharparenright}{\kern0pt}\isanewline%
}%
\SNIP{Hybrids-Paper-Statements:setup:dc4d9e33030a4de3-8}{%
\ \ \ \ val\ lctxt\ {\isacharequal}{\kern0pt}\ Named{\isacharunderscore}{\kern0pt}Target{\isachardot}{\kern0pt}init\ {\isacharbrackleft}{\kern0pt}{\isacharbrackright}{\kern0pt}\ \isactrllocale {\isasymopen}rga{\isacharunderscore}{\kern0pt}syntax{\isasymclose}\ thy\isanewline%
}%
\SNIP{Hybrids-Paper-Statements:setup:dc4d9e33030a4de3-9}{%
\ \ \ \ val\ local{\isacharunderscore}{\kern0pt}abbrevs\ {\isacharequal}{\kern0pt}\ {\isacharhash}{\kern0pt}constants\ {\isacharparenleft}{\kern0pt}Consts{\isachardot}{\kern0pt}dest\ {\isacharparenleft}{\kern0pt}Proof{\isacharunderscore}{\kern0pt}Context{\isachardot}{\kern0pt}consts{\isacharunderscore}{\kern0pt}of\ lctxt{\isacharparenright}{\kern0pt}{\isacharparenright}{\kern0pt}\isanewline%
}%
\SNIP{Hybrids-Paper-Statements:setup:dc4d9e33030a4de3-10}{%
\ \ \ \ \ \ {\isacharbar}{\kern0pt}{\isachargreater}{\kern0pt}\ filter{\isacharunderscore}{\kern0pt}out\ {\isacharparenleft}{\kern0pt}Symtab{\isachardot}{\kern0pt}defined\ gset\ o\ {\isacharhash}{\kern0pt}{\isadigit{1}}{\isacharparenright}{\kern0pt}\isanewline%
}%
\SNIP{Hybrids-Paper-Statements:setup:dc4d9e33030a4de3-11}{%
\ \ \ \ \ \ {\isacharbar}{\kern0pt}{\isachargreater}{\kern0pt}\ maps\ {\isacharparenleft}{\kern0pt}fn\ {\isacharparenleft}{\kern0pt}c{\isacharcomma}{\kern0pt}\ {\isacharparenleft}{\kern0pt}{\isacharunderscore}{\kern0pt}{\isacharcomma}{\kern0pt}\ r{\isacharparenright}{\kern0pt}{\isacharparenright}{\kern0pt}\ {\isacharequal}{\kern0pt}{\isachargreater}{\kern0pt}\ map\ {\isacharparenleft}{\kern0pt}pair\ {\isacharparenleft}{\kern0pt}Long{\isacharunderscore}{\kern0pt}Name{\isachardot}{\kern0pt}base{\isacharunderscore}{\kern0pt}name\ c{\isacharparenright}{\kern0pt}{\isacharparenright}{\kern0pt}\ {\isacharparenleft}{\kern0pt}the{\isacharunderscore}{\kern0pt}list\ r{\isacharparenright}{\kern0pt}{\isacharparenright}{\kern0pt}\isanewline%
}%
\SNIP{Hybrids-Paper-Statements:setup:dc4d9e33030a4de3-12}{%
\ \ \ \ val\ gctxt\ {\isacharequal}{\kern0pt}\ Proof{\isacharunderscore}{\kern0pt}Context{\isachardot}{\kern0pt}init{\isacharunderscore}{\kern0pt}global\ thy\isanewline%
}%
\SNIP{Hybrids-Paper-Statements:setup:dc4d9e33030a4de3-13}{%
\ \ \ \ fun\ shown\ {\isacharparenleft}{\kern0pt}x{\isacharcomma}{\kern0pt}\ t{\isacharparenright}{\kern0pt}\ {\isacharequal}{\kern0pt}\isanewline%
}%
\SNIP{Hybrids-Paper-Statements:setup:dc4d9e33030a4de3-14}{%
\ \ \ \ \ \ {\isacharparenleft}{\kern0pt}case\ Term{\isachardot}{\kern0pt}head{\isacharunderscore}{\kern0pt}of\ {\isacharparenleft}{\kern0pt}Proof{\isacharunderscore}{\kern0pt}Context{\isachardot}{\kern0pt}contract{\isacharunderscore}{\kern0pt}abbrevs\ gctxt\isanewline%
}%
\SNIP{Hybrids-Paper-Statements:setup:dc4d9e33030a4de3-15}{%
\ \ \ \ \ \ \ \ \ \ \ \ {\isacharparenleft}{\kern0pt}Proof{\isacharunderscore}{\kern0pt}Context{\isachardot}{\kern0pt}expand{\isacharunderscore}{\kern0pt}abbrevs\ lctxt\ t{\isacharparenright}{\kern0pt}{\isacharparenright}{\kern0pt}\ of\isanewline%
}%
\SNIP{Hybrids-Paper-Statements:setup:dc4d9e33030a4de3-16}{%
\ \ \ \ \ \ \ \ Const\ {\isacharparenleft}{\kern0pt}d{\isacharcomma}{\kern0pt}\ {\isacharunderscore}{\kern0pt}{\isacharparenright}{\kern0pt}\ {\isacharequal}{\kern0pt}{\isachargreater}{\kern0pt}\ if\ Long{\isacharunderscore}{\kern0pt}Name{\isachardot}{\kern0pt}base{\isacharunderscore}{\kern0pt}name\ d\ {\isacharequal}{\kern0pt}\ x\ then\ {\isacharbrackleft}{\kern0pt}d{\isacharbrackright}{\kern0pt}\ else\ {\isacharbrackleft}{\kern0pt}{\isacharbrackright}{\kern0pt}\isanewline%
}%
\SNIP{Hybrids-Paper-Statements:setup:dc4d9e33030a4de3-17}{%
\ \ \ \ \ \ {\isacharbar}{\kern0pt}\ {\isacharunderscore}{\kern0pt}\ {\isacharequal}{\kern0pt}{\isachargreater}{\kern0pt}\ {\isacharbrackleft}{\kern0pt}{\isacharbrackright}{\kern0pt}{\isacharparenright}{\kern0pt}\isanewline%
}%
\SNIP{Hybrids-Paper-Statements:setup:dc4d9e33030a4de3-18}{%
\ \ \ \ fun\ alias\ d\ thy\ {\isacharequal}{\kern0pt}\isanewline%
}%
\SNIP{Hybrids-Paper-Statements:setup:dc4d9e33030a4de3-19}{%
\ \ \ \ \ \ let\ val\ x\ {\isacharequal}{\kern0pt}\ Long{\isacharunderscore}{\kern0pt}Name{\isachardot}{\kern0pt}base{\isacharunderscore}{\kern0pt}name\ d\ in\isanewline%
}%
\SNIP{Hybrids-Paper-Statements:setup:dc4d9e33030a4de3-20}{%
\ \ \ \ \ \ \ \ if\ can\ {\isacharparenleft}{\kern0pt}Consts{\isachardot}{\kern0pt}the{\isacharunderscore}{\kern0pt}const{\isacharunderscore}{\kern0pt}type\ {\isacharparenleft}{\kern0pt}Sign{\isachardot}{\kern0pt}consts{\isacharunderscore}{\kern0pt}of\ thy{\isacharparenright}{\kern0pt}{\isacharparenright}{\kern0pt}\ {\isacharparenleft}{\kern0pt}Sign{\isachardot}{\kern0pt}intern{\isacharunderscore}{\kern0pt}const\ thy\ {\isacharparenleft}{\kern0pt}{\isachardoublequote}{\kern0pt}rga{\isachardot}{\kern0pt}{\isachardoublequote}{\kern0pt}\ {\isacharcircum}{\kern0pt}\ x{\isacharparenright}{\kern0pt}{\isacharparenright}{\kern0pt}\isanewline%
}%
\SNIP{Hybrids-Paper-Statements:setup:dc4d9e33030a4de3-21}{%
\ \ \ \ \ \ \ \ then\ thy\isanewline%
}%
\SNIP{Hybrids-Paper-Statements:setup:dc4d9e33030a4de3-22}{%
\ \ \ \ \ \ \ \ else\ Sign{\isachardot}{\kern0pt}const{\isacharunderscore}{\kern0pt}alias\ {\isacharparenleft}{\kern0pt}Binding{\isachardot}{\kern0pt}qualify\ true\ {\isachardoublequote}{\kern0pt}rga{\isachardoublequote}{\kern0pt}\ {\isacharparenleft}{\kern0pt}Binding{\isachardot}{\kern0pt}name\ x{\isacharparenright}{\kern0pt}{\isacharparenright}{\kern0pt}\ d\ thy\isanewline%
}%
\SNIP{Hybrids-Paper-Statements:setup:dc4d9e33030a4de3-23}{%
\ \ \ \ \ \ end\isanewline%
}%
\SNIP{Hybrids-Paper-Statements:setup:dc4d9e33030a4de3-24}{%
\ \ in\ fold\ alias\ {\isacharparenleft}{\kern0pt}distinct\ {\isacharparenleft}{\kern0pt}op\ {\isacharequal}{\kern0pt}{\isacharparenright}{\kern0pt}\ {\isacharparenleft}{\kern0pt}maps\ shown\ {\isacharparenleft}{\kern0pt}own\ {\isacharat}{\kern0pt}\ local{\isacharunderscore}{\kern0pt}abbrevs{\isacharparenright}{\kern0pt}{\isacharparenright}{\kern0pt}{\isacharparenright}{\kern0pt}\ thy\ end\isanewline%
}%
\SNIP{Hybrids-Paper-Statements:setup:dc4d9e33030a4de3-25}{%
{\isacartoucheclose}%
}%
\SNIP{Hybrids-Paper-Statements:ML:3e8a28f1a5f71428-0-0}{%
\isanewline\ \ {\isacharparenleft}{\kern0pt}{\isacharasterisk}{\kern0pt}the\ abbreviations\ NAMES\ take\ precedence\ in\ printing\ over\ others\ of\ the\ same\ term{\isacharasterisk}{\kern0pt}{\isacharparenright}{\kern0pt}\isanewline\ \ fun\ hps{\isacharunderscore}{\kern0pt}prefer\ names\ thy\ {\isacharequal}{\kern0pt}\isanewline\ \ \ \ fold\ {\isacharparenleft}{\kern0pt}fn\ n\ {\isacharequal}{\kern0pt}{\isachargreater}{\kern0pt}\ Sign{\isachardot}{\kern0pt}revert{\isacharunderscore}{\kern0pt}abbrev\ {\isachardoublequote}{\kern0pt}{\isachardoublequote}{\kern0pt}\ {\isacharparenleft}{\kern0pt}Sign{\isachardot}{\kern0pt}intern{\isacharunderscore}{\kern0pt}const\ thy\ n{\isacharparenright}{\kern0pt}{\isacharparenright}{\kern0pt}\ names\ thy\isanewline%
}%
\SNIP{Hybrids-Paper-Statements:ML:3e8a28f1a5f71428-0}{%
\isakeywordONE{ML}\isamarkupfalse%
\ {\isacartoucheopen}\isanewline%
}%
\SNIP{Hybrids-Paper-Statements:ML:3e8a28f1a5f71428-1}{%
\ \ {\isacharparenleft}{\kern0pt}{\isacharasterisk}{\kern0pt}the\ abbreviations\ NAMES\ take\ precedence\ in\ printing\ over\ others\ of\ the\ same\ term{\isacharasterisk}{\kern0pt}{\isacharparenright}{\kern0pt}\isanewline%
}%
\SNIP{Hybrids-Paper-Statements:ML:3e8a28f1a5f71428-2}{%
\ \ fun\ hps{\isacharunderscore}{\kern0pt}prefer\ names\ thy\ {\isacharequal}{\kern0pt}\isanewline%
}%
\SNIP{Hybrids-Paper-Statements:ML:3e8a28f1a5f71428-3}{%
\ \ \ \ fold\ {\isacharparenleft}{\kern0pt}fn\ n\ {\isacharequal}{\kern0pt}{\isachargreater}{\kern0pt}\ Sign{\isachardot}{\kern0pt}revert{\isacharunderscore}{\kern0pt}abbrev\ {\isachardoublequote}{\kern0pt}{\isachardoublequote}{\kern0pt}\ {\isacharparenleft}{\kern0pt}Sign{\isachardot}{\kern0pt}intern{\isacharunderscore}{\kern0pt}const\ thy\ n{\isacharparenright}{\kern0pt}{\isacharparenright}{\kern0pt}\ names\ thy\isanewline%
}%
\SNIP{Hybrids-Paper-Statements:ML:3e8a28f1a5f71428-4}{%
{\isacartoucheclose}%
\endisatagML
{\isafoldML}%
\isadelimML
\endisadelimML
\isadelimdocument
\endisadelimdocument
\isatagdocument%
}%
\SNIP{Hybrids-Paper-Statements:setup:c6eb5f368cde96ed-0-0}{%
hps{\isacharunderscore}{\kern0pt}prefer\ {\isacharbrackleft}{\kern0pt}{\isachardoublequote}{\kern0pt}gma{\isacharunderscore}{\kern0pt}ex{\isacharunderscore}{\kern0pt}A{\isadigit{0}}{\isachardoublequote}{\kern0pt}{\isacharcomma}{\kern0pt}\ {\isachardoublequote}{\kern0pt}gpg{\isacharunderscore}{\kern0pt}ctl{\isacharunderscore}{\kern0pt}idf{\isachardoublequote}{\kern0pt}{\isacharcomma}{\kern0pt}\ {\isachardoublequote}{\kern0pt}gpg{\isacharunderscore}{\kern0pt}ctl{\isacharunderscore}{\kern0pt}PiNN{\isachardoublequote}{\kern0pt}{\isacharbrackright}{\kern0pt}%
}%
\SNIP{Hybrids-Paper-Statements:setup:c6eb5f368cde96ed-0}{%
\isakeywordONE{setup}\isamarkupfalse%
\ {\Cartouche{Hybrids-Paper-Statements:setup:c6eb5f368cde96ed}{0}{0}}%
\endisatagML
{\isafoldML}%
\isadelimML
\endisadelimML
\isadelimdocument
\endisadelimdocument
\isatagdocument%
}%
\SNIP{Hybrids-Paper-Statements:thm:gzf-base-def-0}{%
\isakeywordONE{thm}\isamarkupfalse%
\ gzf{\isacharunderscore}{\kern0pt}base{\isacharunderscore}{\kern0pt}def%
\isanewline%
}%
\SNIP{Hybrids-Paper-Statements:thm:gzf-base-def-1}{%
\isa{\isaconst{gzf{\isacharunderscore}{\kern0pt}base}\ {\isacharequal}{\kern0pt}\ {\isacharbraceleft}{\kern0pt}\isaconst{PSati}{\isacharcomma}{\kern0pt}\ \isaconst{PInf}{\isacharbraceright}{\kern0pt}}%
}%
\SNIP{Hybrids-Paper-Statements:thm:gzf-full-def-0}{%
\isakeywordONE{thm}\isamarkupfalse%
\ gzf{\isacharunderscore}{\kern0pt}full{\isacharunderscore}{\kern0pt}def%
\isanewline%
}%
\SNIP{Hybrids-Paper-Statements:thm:gzf-full-def-1}{%
\isa{\isaconst{gzf{\isacharunderscore}{\kern0pt}full}\ {\isacharequal}{\kern0pt}\ {\isacharbraceleft}{\kern0pt}\isaconst{PSati}{\isacharcomma}{\kern0pt}\ \isaconst{PInf}{\isacharcomma}{\kern0pt}\ \isaconst{PNind}{\isacharcomma}{\kern0pt}\ \isaconst{PFound}{\isacharbraceright}{\kern0pt}}%
}%
\SNIP{Hybrids-Paper-Statements:thm:gzf-minus-def-0}{%
\isakeywordONE{thm}\isamarkupfalse%
\ gzf{\isacharunderscore}{\kern0pt}minus{\isacharunderscore}{\kern0pt}def%
\isanewline%
}%
\SNIP{Hybrids-Paper-Statements:thm:gzf-minus-def-1}{%
\isa{\isaconst{gzf{\isacharunderscore}{\kern0pt}minus}\ {\isacharequal}{\kern0pt}\ {\isacharbraceleft}{\kern0pt}\isaconst{PInf}{\isacharbraceright}{\kern0pt}}%
}%
\SNIP{Hybrids-Paper-Statements:thm:gzf-ent-re-0}{%
\isakeywordONE{thm}\isamarkupfalse%
\ gzf{\isacharunderscore}{\kern0pt}ent{\isacharunderscore}{\kern0pt}re%
\isanewline%
}%
\SNIP{Hybrids-Paper-Statements:thm:gzf-ent-re-1}{%
\isa{\isaconst{renp}\ {\isacharparenleft}{\kern0pt}{\isasymlambda}\isabound{z}{\isachardot}{\kern0pt}\ \isaconst{rga{\isachardot}{\kern0pt}gzf{\isacharunderscore}{\kern0pt}ent}\ \isavar{gp}\ {\isacharparenleft}{\kern0pt}\isaconst{decode}\ {\isacharparenleft}{\kern0pt}\isaconst{cpx}\ \isabound{z}{\isacharparenright}{\kern0pt}{\isacharparenright}{\kern0pt}\ {\isacharparenleft}{\kern0pt}\isaconst{decode}\ {\isacharparenleft}{\kern0pt}\isaconst{cpy}\ \isabound{z}{\isacharparenright}{\kern0pt}{\isacharparenright}{\kern0pt}{\isacharparenright}{\kern0pt}}%
}%
\SNIP{Hybrids-Paper-Statements:thm:full-zf-model-def-0}{%
\isakeywordONE{thm}\isamarkupfalse%
\ full{\isacharunderscore}{\kern0pt}zf{\isacharunderscore}{\kern0pt}model{\isacharunderscore}{\kern0pt}def%
\isanewline%
}%
\SNIP{Hybrids-Paper-Statements:thm:full-zf-model-def-1}{%
\isa{\isaconst{full{\isacharunderscore}{\kern0pt}zf{\isacharunderscore}{\kern0pt}model}\ \isavar{mem}\ \isavar{memp}\ \isavar{mpair}\ \isavar{muni}\ \isavar{mpow}\ \isavar{mrep}\ \isavar{msep}\ \isavar{mch}\ \isavar{momg}\ {\isasymequiv}\ \isaconst{zf{\isacharunderscore}{\kern0pt}model{\isacharunderscore}{\kern0pt}core}\ \isavar{mem}\ \isavar{memp}\ \isavar{mpair}\ \isavar{muni}\ \isavar{mpow}\ \isavar{mrep}\ \isavar{msep}\ \isavar{mch}\ {\isasymand}\ \isaconst{zm{\isacharunderscore}{\kern0pt}inf}\ \isavar{mem}\ \isavar{memp}\ \isavar{mpair}\ \isavar{muni}\ \isavar{momg}}%
}%
\SNIP{Hybrids-Paper-Statements:thm:gz-fpmodel-def-0}{%
\isakeywordONE{thm}\isamarkupfalse%
\ gz{\isacharunderscore}{\kern0pt}fpmodel{\isacharunderscore}{\kern0pt}def%
\isanewline%
}%
\SNIP{Hybrids-Paper-Statements:thm:gz-fpmodel-def-1}{%
\isa{\isaconst{gz{\isacharunderscore}{\kern0pt}fpmodel}\ \isavar{mem}\ \isavar{memp}\ \isavar{mpair}\ \isavar{muni}\ \isavar{mpow}\ \isavar{mrep}\ \isavar{msep}\ \isavar{momg}\ \isavar{mch}\ \isavar{gzh}\ \isavar{gzv}\ {\isasymequiv}\ \isaconst{gz{\isacharunderscore}{\kern0pt}fpmodel{\isacharunderscore}{\kern0pt}core}\ \isavar{mem}\ \isavar{memp}\ \isavar{mpair}\ \isavar{muni}\ \isavar{mpow}\ \isavar{mrep}\ \isavar{msep}\ \isavar{momg}\ \isavar{mch}\ \isavar{gzh}\ \isavar{gzv}\ {\isasymand}\ \isaconst{zm{\isacharunderscore}{\kern0pt}inf}\ \isavar{mem}\ \isavar{memp}\ \isavar{mpair}\ \isavar{muni}\ \isavar{momg}}%
}%
\SNIP{Hybrids-Paper-Statements:thm:gzcm-model2-def-0}{%
\isakeywordONE{thm}\isamarkupfalse%
\ gzcm{\isacharunderscore}{\kern0pt}model{\isadigit{2}}{\isacharunderscore}{\kern0pt}def%
\isanewline%
}%
\SNIP{Hybrids-Paper-Statements:thm:gzcm-model2-def-1}{%
\isa{\isaconst{gzcm{\isacharunderscore}{\kern0pt}model{\isadigit{2}}}\ \isavar{mem}\ \isavar{memp}\ \isavar{mpair}\ \isavar{muni}\ \isavar{mpow}\ \isavar{mrep}\ \isavar{msep}\ \isavar{momg}\ \isavar{mch}\ \isavar{gzh}\ \isavar{gzv}\ \isavar{ClsS}\ \isavar{ClsR}\ {\isasymequiv}\ \isaconst{gzcm{\isacharunderscore}{\kern0pt}model{\isadigit{2}}{\isacharunderscore}{\kern0pt}core}\ \isavar{mem}\ \isavar{memp}\ \isavar{mpair}\ \isavar{muni}\ \isavar{mpow}\ \isavar{mrep}\ \isavar{msep}\ \isavar{momg}\ \isavar{mch}\ \isavar{gzh}\ \isavar{gzv}\ \isavar{ClsS}\ \isavar{ClsR}\ {\isasymand}\ \isaconst{zm{\isacharunderscore}{\kern0pt}inf}\ \isavar{mem}\ \isavar{memp}\ \isavar{mpair}\ \isavar{muni}\ \isavar{momg}}%
}%
\SNIP{Hybrids-Paper-Statements:thm:hf-model-core-0}{%
\isakeywordONE{thm}\isamarkupfalse%
\ hf{\isacharunderscore}{\kern0pt}model{\isacharunderscore}{\kern0pt}core%
\isanewline%
}%
\SNIP{Hybrids-Paper-Statements:thm:hf-model-core-1}{%
\isa{\isaconst{zf{\isacharunderscore}{\kern0pt}model{\isacharunderscore}{\kern0pt}core}\ \isaconst{hmem}\ \isaconst{hemp}\ \isaconst{hpair}\ \isaconst{huni}\ \isaconst{hpow}\ \isaconst{hrep}\ \isaconst{hsep}\ \isaconst{hch}}%
}%
\SNIP{Hybrids-Paper-Statements:thm:hf-no-inf-0}{%
\isakeywordONE{thm}\isamarkupfalse%
\ hf{\isacharunderscore}{\kern0pt}no{\isacharunderscore}{\kern0pt}inf%
\isanewline%
}%
\SNIP{Hybrids-Paper-Statements:thm:hf-no-inf-1}{%
\isa{{\isasymnexists}\isabound{momg}{\isachardot}{\kern0pt}\ \isaconst{zm{\isacharunderscore}{\kern0pt}inf}\ \isaconst{hmem}\ \isaconst{hemp}\ \isaconst{hpair}\ \isaconst{huni}\ \isabound{momg}}%
}%
\SNIP{Hybrids-Paper-Statements:thm:hf-not-wmodel-0}{%
\isakeywordONE{thm}\isamarkupfalse%
\ hf{\isacharunderscore}{\kern0pt}not{\isacharunderscore}{\kern0pt}wmodel%
\isanewline%
}%
\SNIP{Hybrids-Paper-Statements:thm:hf-not-wmodel-1}{%
\isa{{\isasymnot}\ \isaconst{gz{\isacharunderscore}{\kern0pt}wmodel}\ \isaconst{hmem}\ \isaconst{hemp}\ \isaconst{hpair}\ \isaconst{huni}\ \isaconst{hpow}\ \isaconst{hrep}\ \isaconst{hsep}\ \isavar{momg}\ \isaconst{hch}}%
}%
\SNIP{Hybrids-Paper-Statements:thm:cz-tblZFCS-ConE-at-0}{%
\isakeywordONE{thm}\isamarkupfalse%
\ cz{\isacharunderscore}{\kern0pt}tblZFCS{\isacharunderscore}{\kern0pt}ConE{\isacharunderscore}{\kern0pt}at%
\isanewline%
}%
\SNIP{Hybrids-Paper-Statements:thm:cz-tblZFCS-ConE-at-1}{%
\isa{{\isasymlbrakk}\isaconst{PNind}\ {\isasymin}\ \isavar{gp}{\isacharsemicolon}{\kern0pt}\ \isaconst{PSati}\ {\isasymin}\ \isavar{gp}{\isacharsemicolon}{\kern0pt}\ \isaconst{PInf}\ {\isasymin}\ \isavar{gp}{\isasymrbrakk}\ {\isasymLongrightarrow}\ \isaconst{rga{\isachardot}{\kern0pt}gzf{\isacharunderscore}{\kern0pt}ent}\ \isavar{gp}\ {\isasymemptyset}\ {\isacharparenleft}{\kern0pt}\isaconst{rga{\isachardot}{\kern0pt}ConOf}\ {\isacharparenleft}{\kern0pt}\isaconst{rga{\isachardot}{\kern0pt}iChkD}\ {\isacharparenleft}{\kern0pt}\isaconst{rga{\isachardot}{\kern0pt}drvChkIdxG}\ \isaconst{rga{\isachardot}{\kern0pt}cz{\isacharunderscore}{\kern0pt}tblZFCS}{\isacharparenright}{\kern0pt}{\isacharparenright}{\kern0pt}\ \isaconst{rga{\isachardot}{\kern0pt}cz{\isacharunderscore}{\kern0pt}badE}{\isacharparenright}{\kern0pt}}%
}%
\SNIP{Hybrids-Paper-Statements:thm:cz-tblZFCS-ConE-full-0}{%
\isakeywordONE{thm}\isamarkupfalse%
\ cz{\isacharunderscore}{\kern0pt}tblZFCS{\isacharunderscore}{\kern0pt}ConE{\isacharunderscore}{\kern0pt}full%
\isanewline%
}%
\SNIP{Hybrids-Paper-Statements:thm:cz-tblZFCS-ConE-full-1}{%
\isa{\isaconst{gzf{\isacharunderscore}{\kern0pt}full{\isacharunderscore}{\kern0pt}ent}\ {\isasymemptyset}\ {\isacharparenleft}{\kern0pt}\isaconst{rga{\isachardot}{\kern0pt}ConOf}\ {\isacharparenleft}{\kern0pt}\isaconst{rga{\isachardot}{\kern0pt}iChkD}\ {\isacharparenleft}{\kern0pt}\isaconst{rga{\isachardot}{\kern0pt}drvChkIdxG}\ \isaconst{rga{\isachardot}{\kern0pt}cz{\isacharunderscore}{\kern0pt}tblZFCS}{\isacharparenright}{\kern0pt}{\isacharparenright}{\kern0pt}\ \isaconst{rga{\isachardot}{\kern0pt}cz{\isacharunderscore}{\kern0pt}badE}{\isacharparenright}{\kern0pt}}%
}%
\SNIP{Hybrids-Paper-Statements:thm:cz-tblFinCS-ConE-at-0}{%
\isakeywordONE{thm}\isamarkupfalse%
\ cz{\isacharunderscore}{\kern0pt}tblFinCS{\isacharunderscore}{\kern0pt}ConE{\isacharunderscore}{\kern0pt}at%
\isanewline%
}%
\SNIP{Hybrids-Paper-Statements:thm:cz-tblFinCS-ConE-at-1}{%
\isa{{\isasymlbrakk}\isaconst{PNind}\ {\isasymin}\ \isavar{gp}{\isacharsemicolon}{\kern0pt}\ \isaconst{PSati}\ {\isasymin}\ \isavar{gp}{\isasymrbrakk}\ {\isasymLongrightarrow}\ \isaconst{rga{\isachardot}{\kern0pt}gzf{\isacharunderscore}{\kern0pt}ent}\ \isavar{gp}\ {\isasymemptyset}\ {\isacharparenleft}{\kern0pt}\isaconst{rga{\isachardot}{\kern0pt}ConOf}\ {\isacharparenleft}{\kern0pt}\isaconst{rga{\isachardot}{\kern0pt}iChkD}\ {\isacharparenleft}{\kern0pt}\isaconst{rga{\isachardot}{\kern0pt}drvChkIdxG}\ \isaconst{rga{\isachardot}{\kern0pt}cz{\isacharunderscore}{\kern0pt}tblFinCS}{\isacharparenright}{\kern0pt}{\isacharparenright}{\kern0pt}\ \isaconst{rga{\isachardot}{\kern0pt}cz{\isacharunderscore}{\kern0pt}badE}{\isacharparenright}{\kern0pt}}%
}%
\SNIP{Hybrids-Paper-Statements:thm:gml-der-pres-0}{%
\isakeywordONE{thm}\isamarkupfalse%
\ gml{\isacharunderscore}{\kern0pt}der{\isacharunderscore}{\kern0pt}pres%
\isanewline%
}%
\SNIP{Hybrids-Paper-Statements:thm:gml-der-pres-1}{%
\isa{\isaconst{gml{\isacharunderscore}{\kern0pt}derF}\ \isavar{n}\ \isavar{J}\ {\isasymLongrightarrow}\ \isaconst{gml{\isacharunderscore}{\kern0pt}presJ}\ \isavar{n}\ \isavar{J}}%
}%
\SNIP{Hybrids-Paper-Statements:thm:gml-der-eqSubTy-0}{%
\isakeywordONE{thm}\isamarkupfalse%
\ gml{\isacharunderscore}{\kern0pt}der{\isacharunderscore}{\kern0pt}eqSubTy%
\isanewline%
}%
\SNIP{Hybrids-Paper-Statements:thm:gml-der-eqSubTy-1}{%
\isa{{\isasymlbrakk}\isaconst{gml{\isacharunderscore}{\kern0pt}derF}\ \isavar{n}\ {\isacharparenleft}{\kern0pt}\isaconst{JElEq}\ \isavar{{\isasymGamma}}\ \isavar{a}\ \isavar{a{\isacharprime}{\kern0pt}}\ \isavar{A}{\isacharparenright}{\kern0pt}{\isacharsemicolon}{\kern0pt}\ \isaconst{gml{\isacharunderscore}{\kern0pt}derF}\ \isavar{n}\ {\isacharparenleft}{\kern0pt}\isaconst{JTy}\ {\isacharparenleft}{\kern0pt}\isavar{A}\ {\isacharhash}{\kern0pt}\ \isavar{{\isasymGamma}}{\isacharparenright}{\kern0pt}\ \isavar{B}{\isacharparenright}{\kern0pt}{\isasymrbrakk}\ {\isasymLongrightarrow}\ \isaconst{gml{\isacharunderscore}{\kern0pt}derF}\ \isavar{n}\ {\isacharparenleft}{\kern0pt}\isaconst{JTyEq}\ \isavar{{\isasymGamma}}\ {\isacharparenleft}{\kern0pt}\isaconst{gml{\isacharunderscore}{\kern0pt}instT}\ \isavar{a}\ \isavar{B}{\isacharparenright}{\kern0pt}\ {\isacharparenleft}{\kern0pt}\isaconst{gml{\isacharunderscore}{\kern0pt}instT}\ \isavar{a{\isacharprime}{\kern0pt}}\ \isavar{B}{\isacharparenright}{\kern0pt}{\isacharparenright}{\kern0pt}}%
}%
\SNIP{Hybrids-Paper-Statements:thm:gml-uex-peano4-0}{%
\isakeywordONE{thm}\isamarkupfalse%
\ gml{\isacharunderscore}{\kern0pt}uex{\isacharunderscore}{\kern0pt}peano{\isadigit{4}}%
\isanewline%
}%
\SNIP{Hybrids-Paper-Statements:thm:gml-uex-peano4-1}{%
\isa{\isaconst{gml{\isacharunderscore}{\kern0pt}uder}\ {\isacharparenleft}{\kern0pt}\isaconst{gmluJEl}\ {\isacharbrackleft}{\kern0pt}{\isacharbrackright}{\kern0pt}\ {\isacharparenleft}{\kern0pt}\isaconst{gmluLam}\ \isaconst{gmluNat}\ {\isacharparenleft}{\kern0pt}\isaconst{gmluLam}\ \isaconst{gml{\isacharunderscore}{\kern0pt}uexId}\ {\isacharparenleft}{\kern0pt}\isaconst{gmluFinEl}\ {\isacharparenleft}{\kern0pt}\isaconst{Suc}\ {\isadigit{0}}{\isacharparenright}{\kern0pt}\ {\isadigit{0}}{\isacharparenright}{\kern0pt}{\isacharparenright}{\kern0pt}{\isacharparenright}{\kern0pt}\ {\isacharparenleft}{\kern0pt}\isaconst{gmluPi}\ \isaconst{gmluNat}\ {\isacharparenleft}{\kern0pt}\isaconst{gmluPi}\ \isaconst{gml{\isacharunderscore}{\kern0pt}uexId}\ {\isacharparenleft}{\kern0pt}\isaconst{gmluFin}\ {\isadigit{0}}{\isacharparenright}{\kern0pt}{\isacharparenright}{\kern0pt}{\isacharparenright}{\kern0pt}{\isacharparenright}{\kern0pt}}%
}%
\SNIP{Hybrids-Paper-Statements:thm:gms-gml-smith-0}{%
\isakeywordONE{thm}\isamarkupfalse%
\ gms{\isacharunderscore}{\kern0pt}gml{\isacharunderscore}{\kern0pt}smith%
\isanewline%
}%
\SNIP{Hybrids-Paper-Statements:thm:gms-gml-smith-1}{%
\isa{{\isasymlbrakk}\isaconst{gml{\isacharunderscore}{\kern0pt}der}\ \isavar{J}{\isacharsemicolon}{\kern0pt}\ \isaconst{gms{\isacharunderscore}{\kern0pt}gml{\isacharunderscore}{\kern0pt}vctx}\ {\isacharparenleft}{\kern0pt}\isaconst{gms{\isacharunderscore}{\kern0pt}gml{\isacharunderscore}{\kern0pt}ctx}\ \isavar{J}{\isacharparenright}{\kern0pt}{\isasymrbrakk}\ {\isasymLongrightarrow}\ \isaconst{gms{\isacharunderscore}{\kern0pt}gml{\isacharunderscore}{\kern0pt}erJ}\ \isaconst{gms{\isacharunderscore}{\kern0pt}sder{\isacharunderscore}{\kern0pt}noU}\ \isavar{J}}%
}%
\SNIP{Hybrids-Paper-Statements:thm:gms-gmu-smith-0}{%
\isakeywordONE{thm}\isamarkupfalse%
\ gms{\isacharunderscore}{\kern0pt}gmu{\isacharunderscore}{\kern0pt}smith%
\isanewline%
}%
\SNIP{Hybrids-Paper-Statements:thm:gms-gmu-smith-1}{%
\isa{{\isasymlbrakk}\isaconst{gml{\isacharunderscore}{\kern0pt}uder}\ \isavar{J}{\isacharsemicolon}{\kern0pt}\ \isaconst{gms{\isacharunderscore}{\kern0pt}gmu{\isacharunderscore}{\kern0pt}vctx}\ {\isacharparenleft}{\kern0pt}\isaconst{gms{\isacharunderscore}{\kern0pt}gmu{\isacharunderscore}{\kern0pt}ctx}\ \isavar{J}{\isacharparenright}{\kern0pt}{\isasymrbrakk}\ {\isasymLongrightarrow}\ \isaconst{gms{\isacharunderscore}{\kern0pt}gmu{\isacharunderscore}{\kern0pt}erJ}\ \isaconst{gms{\isacharunderscore}{\kern0pt}sder}\ \isavar{J}}%
}%
\SNIP{Hybrids-Paper-Statements:thm:gmsa-gml-iff-0}{%
\isakeywordONE{thm}\isamarkupfalse%
\ gmsa{\isacharunderscore}{\kern0pt}gml{\isacharunderscore}{\kern0pt}iff%
\isanewline%
}%
\SNIP{Hybrids-Paper-Statements:thm:gmsa-gml-iff-1}{%
\isa{{\isasymforall}\isabound{{\isasymDelta}}\ \isabound{{\isasymsigma}}\ \isabound{{\isasymGamma}}{\isachardot}{\kern0pt}\ \isavar{J}\ {\isasymnoteq}\ \isaconst{JMor}\ \isabound{{\isasymDelta}}\ \isabound{{\isasymsigma}}\ \isabound{{\isasymGamma}}\ {\isasymLongrightarrow}\ {\isacharparenleft}{\kern0pt}\isaconst{gml{\isacharunderscore}{\kern0pt}der}\ \isavar{J}\ {\isasymand}\ \isaconst{gms{\isacharunderscore}{\kern0pt}gml{\isacharunderscore}{\kern0pt}vctx}\ {\isacharparenleft}{\kern0pt}\isaconst{gms{\isacharunderscore}{\kern0pt}gml{\isacharunderscore}{\kern0pt}ctx}\ \isavar{J}{\isacharparenright}{\kern0pt}{\isacharparenright}{\kern0pt}\ {\isacharequal}{\kern0pt}\ \isaconst{gmsa{\isacharunderscore}{\kern0pt}gml{\isacharunderscore}{\kern0pt}emJ}\ \isaconst{gmsa{\isacharunderscore}{\kern0pt}der{\isacharunderscore}{\kern0pt}noU}\ \isavar{J}}%
}%
\SNIP{Hybrids-Paper-Statements:thm:gmsa-gmu-iff-0}{%
\isakeywordONE{thm}\isamarkupfalse%
\ gmsa{\isacharunderscore}{\kern0pt}gmu{\isacharunderscore}{\kern0pt}iff%
\isanewline%
}%
\SNIP{Hybrids-Paper-Statements:thm:gmsa-gmu-iff-1}{%
\isa{{\isasymforall}\isabound{{\isasymDelta}}\ \isabound{{\isasymsigma}}\ \isabound{{\isasymGamma}}{\isachardot}{\kern0pt}\ \isavar{J}\ {\isasymnoteq}\ \isaconst{gmluJMor}\ \isabound{{\isasymDelta}}\ \isabound{{\isasymsigma}}\ \isabound{{\isasymGamma}}\ {\isasymLongrightarrow}\ {\isacharparenleft}{\kern0pt}\isaconst{gml{\isacharunderscore}{\kern0pt}uder}\ \isavar{J}\ {\isasymand}\ \isaconst{gms{\isacharunderscore}{\kern0pt}gmu{\isacharunderscore}{\kern0pt}vctx}\ {\isacharparenleft}{\kern0pt}\isaconst{gms{\isacharunderscore}{\kern0pt}gmu{\isacharunderscore}{\kern0pt}ctx}\ \isavar{J}{\isacharparenright}{\kern0pt}{\isacharparenright}{\kern0pt}\ {\isacharequal}{\kern0pt}\ \isaconst{gmsa{\isacharunderscore}{\kern0pt}gmu{\isacharunderscore}{\kern0pt}emJ}\ \isaconst{gmsa{\isacharunderscore}{\kern0pt}der}\ \isavar{J}}%
}%
\SNIP{Hybrids-Paper-Statements:thm:gms-sd-uip-0}{%
\isakeywordONE{thm}\isamarkupfalse%
\ gms{\isacharunderscore}{\kern0pt}sd{\isacharunderscore}{\kern0pt}uip%
\isanewline%
}%
\SNIP{Hybrids-Paper-Statements:thm:gms-sd-uip-1}{%
\isa{{\isasymlbrakk}\isaconst{gms{\isacharunderscore}{\kern0pt}jEl}\ \isavar{u}\ \isavar{{\isasymDelta}}\ \isavar{w}\ {\isacharparenleft}{\kern0pt}\isaconst{gmsId}\ \isavar{X}\ \isavar{x}\ \isavar{y}{\isacharparenright}{\kern0pt}{\isacharsemicolon}{\kern0pt}\ \isaconst{gms{\isacharunderscore}{\kern0pt}jTy}\ \isavar{u}\ \isavar{{\isasymDelta}}\ \isavar{X}{\isacharsemicolon}{\kern0pt}\ \isaconst{gms{\isacharunderscore}{\kern0pt}jEl}\ \isavar{u}\ \isavar{{\isasymDelta}}\ \isavar{x}\ \isavar{X}{\isacharsemicolon}{\kern0pt}\ \isaconst{gms{\isacharunderscore}{\kern0pt}jEl}\ \isavar{u}\ \isavar{{\isasymDelta}}\ \isavar{y}\ \isavar{X}{\isasymrbrakk}\ {\isasymLongrightarrow}\ \isaconst{gms{\isacharunderscore}{\kern0pt}jElEq}\ \isavar{u}\ \isavar{{\isasymDelta}}\ \isavar{w}\ \isaconst{gmsRefl}\ {\isacharparenleft}{\kern0pt}\isaconst{gmsId}\ \isavar{X}\ \isavar{x}\ \isavar{y}{\isacharparenright}{\kern0pt}}%
}%
\SNIP{Hybrids-Paper-Statements:thm:gml-sets-consistent-0}{%
\isakeywordONE{thm}\isamarkupfalse%
\ gml{\isacharunderscore}{\kern0pt}sets{\isacharunderscore}{\kern0pt}consistent%
\isanewline%
}%
\SNIP{Hybrids-Paper-Statements:thm:gml-sets-consistent-1}{%
\isa{\isaconst{gz{\isacharunderscore}{\kern0pt}fpmodel}\ \isavar{mem}\ \isavar{memp}\ \isavar{mpair}\ \isavar{muni}\ \isavar{mpow}\ \isavar{mrep}\ \isavar{msep}\ \isavar{momg}\ \isavar{mch}\ \isavar{gzh}\ \isavar{gzv}\ {\isasymLongrightarrow}\ {\isasymnot}\ \isaconst{gml{\isacharunderscore}{\kern0pt}der}\ {\isacharparenleft}{\kern0pt}\isaconst{JEl}\ {\isacharbrackleft}{\kern0pt}{\isacharbrackright}{\kern0pt}\ \isavar{c}\ {\isacharparenleft}{\kern0pt}\isaconst{gmlFin}\ {\isadigit{0}}{\isacharparenright}{\kern0pt}{\isacharparenright}{\kern0pt}\isasep\isanewline%
}%
\SNIP{Hybrids-Paper-Statements:thm:gml-sets-consistent-2}{%
\isaconst{gz{\isacharunderscore}{\kern0pt}fpmodel}\ \isavar{mem}\ \isavar{memp}\ \isavar{mpair}\ \isavar{muni}\ \isavar{mpow}\ \isavar{mrep}\ \isavar{msep}\ \isavar{momg}\ \isavar{mch}\ \isavar{gzh}\ \isavar{gzv}\ {\isasymLongrightarrow}\ {\isasymnot}\ \isaconst{gml{\isacharunderscore}{\kern0pt}der}\ {\isacharparenleft}{\kern0pt}\isaconst{JElEq}\ {\isacharbrackleft}{\kern0pt}{\isacharbrackright}{\kern0pt}\ \isaconst{gmlZero}\ {\isacharparenleft}{\kern0pt}\isaconst{gmlSuc}\ \isaconst{gmlZero}{\isacharparenright}{\kern0pt}\ \isaconst{gmlNat}{\isacharparenright}{\kern0pt}}%
}%
\SNIP{Hybrids-Paper-Statements:thm:gml-sets-consistent-cm-0}{%
\isakeywordONE{thm}\isamarkupfalse%
\ gml{\isacharunderscore}{\kern0pt}sets{\isacharunderscore}{\kern0pt}consistent{\isacharunderscore}{\kern0pt}cm%
\isanewline%
}%
\SNIP{Hybrids-Paper-Statements:thm:gml-sets-consistent-cm-1}{%
\isa{\isaconst{gzcm{\isacharunderscore}{\kern0pt}model{\isadigit{2}}}\ \isavar{mem}\ \isavar{memp}\ \isavar{mpair}\ \isavar{muni}\ \isavar{mpow}\ \isavar{mrep}\ \isavar{msep}\ \isavar{momg}\ \isavar{mch}\ \isavar{gzh}\ \isavar{gzv}\ \isavar{ClsS}\ \isavar{ClsR}\ {\isasymLongrightarrow}\ {\isasymnot}\ \isaconst{gml{\isacharunderscore}{\kern0pt}der}\ {\isacharparenleft}{\kern0pt}\isaconst{JEl}\ {\isacharbrackleft}{\kern0pt}{\isacharbrackright}{\kern0pt}\ \isavar{c}\ {\isacharparenleft}{\kern0pt}\isaconst{gmlFin}\ {\isadigit{0}}{\isacharparenright}{\kern0pt}{\isacharparenright}{\kern0pt}\isasep\isanewline%
}%
\SNIP{Hybrids-Paper-Statements:thm:gml-sets-consistent-cm-2}{%
\isaconst{gzcm{\isacharunderscore}{\kern0pt}model{\isadigit{2}}}\ \isavar{mem}\ \isavar{memp}\ \isavar{mpair}\ \isavar{muni}\ \isavar{mpow}\ \isavar{mrep}\ \isavar{msep}\ \isavar{momg}\ \isavar{mch}\ \isavar{gzh}\ \isavar{gzv}\ \isavar{ClsS}\ \isavar{ClsR}\ {\isasymLongrightarrow}\ {\isasymnot}\ \isaconst{gml{\isacharunderscore}{\kern0pt}der}\ {\isacharparenleft}{\kern0pt}\isaconst{JElEq}\ {\isacharbrackleft}{\kern0pt}{\isacharbrackright}{\kern0pt}\ \isaconst{gmlZero}\ {\isacharparenleft}{\kern0pt}\isaconst{gmlSuc}\ \isaconst{gmlZero}{\isacharparenright}{\kern0pt}\ \isaconst{gmlNat}{\isacharparenright}{\kern0pt}}%
}%
\SNIP{Hybrids-Paper-Statements:thm:gml-sets-fin-consistent-0}{%
\isakeywordONE{thm}\isamarkupfalse%
\ gml{\isacharunderscore}{\kern0pt}sets{\isacharunderscore}{\kern0pt}fin{\isacharunderscore}{\kern0pt}consistent%
\isanewline%
}%
\SNIP{Hybrids-Paper-Statements:thm:gml-sets-fin-consistent-1}{%
\isa{{\isasymnot}\ \isaconst{gml{\isacharunderscore}{\kern0pt}der{\isacharunderscore}{\kern0pt}fin}\ {\isacharparenleft}{\kern0pt}\isaconst{JEl}\ {\isacharbrackleft}{\kern0pt}{\isacharbrackright}{\kern0pt}\ \isavar{c}\ {\isacharparenleft}{\kern0pt}\isaconst{gmlFin}\ {\isadigit{0}}{\isacharparenright}{\kern0pt}{\isacharparenright}{\kern0pt}}%
}%
\SNIP{Hybrids-Paper-Statements:thm:gml-sets-fin-neq-0}{%
\isakeywordONE{thm}\isamarkupfalse%
\ gml{\isacharunderscore}{\kern0pt}sets{\isacharunderscore}{\kern0pt}fin{\isacharunderscore}{\kern0pt}neq%
\isanewline%
}%
\SNIP{Hybrids-Paper-Statements:thm:gml-sets-fin-neq-1}{%
\isa{{\isasymnot}\ \isaconst{gml{\isacharunderscore}{\kern0pt}der{\isacharunderscore}{\kern0pt}fin}\ {\isacharparenleft}{\kern0pt}\isaconst{JElEq}\ {\isacharbrackleft}{\kern0pt}{\isacharbrackright}{\kern0pt}\ {\isacharparenleft}{\kern0pt}\isaconst{gmlFinEl}\ {\isadigit{2}}\ {\isadigit{0}}{\isacharparenright}{\kern0pt}\ {\isacharparenleft}{\kern0pt}\isaconst{gmlFinEl}\ {\isadigit{2}}\ {\isadigit{1}}{\isacharparenright}{\kern0pt}\ {\isacharparenleft}{\kern0pt}\isaconst{gmlFin}\ {\isadigit{2}}{\isacharparenright}{\kern0pt}{\isacharparenright}{\kern0pt}}%
}%
\SNIP{Hybrids-Paper-Statements:thm:gml-u-consistent-0}{%
\isakeywordONE{thm}\isamarkupfalse%
\ gml{\isacharunderscore}{\kern0pt}u{\isacharunderscore}{\kern0pt}consistent%
\isanewline%
}%
\SNIP{Hybrids-Paper-Statements:thm:gml-u-consistent-1}{%
\isa{{\isasymlbrakk}\isaconst{gz{\isacharunderscore}{\kern0pt}fpmodel}\ \isavar{mem}\ \isavar{memp}\ \isavar{mpair}\ \isavar{muni}\ \isavar{mpow}\ \isavar{mrep}\ \isavar{msep}\ \isavar{momg}\ \isavar{mch}\ \isavar{gzh}\ \isavar{gzv}{\isacharsemicolon}{\kern0pt}\ \isaconst{gzf{\isacharunderscore}{\kern0pt}frm{\isachardot}{\kern0pt}gml{\isacharunderscore}{\kern0pt}psat}\ \isavar{mem}\ \isavar{{\isasymeta}}\ \isaconst{rga{\isachardot}{\kern0pt}gml{\isacharunderscore}{\kern0pt}uZ}\ \isaconst{True}{\isasymrbrakk}\ {\isasymLongrightarrow}\ {\isasymnot}\ \isaconst{gml{\isacharunderscore}{\kern0pt}uder}\ {\isacharparenleft}{\kern0pt}\isaconst{gmluJEl}\ {\isacharbrackleft}{\kern0pt}{\isacharbrackright}{\kern0pt}\ \isavar{c}\ {\isacharparenleft}{\kern0pt}\isaconst{gmluFin}\ {\isadigit{0}}{\isacharparenright}{\kern0pt}{\isacharparenright}{\kern0pt}\isasep\isanewline%
}%
\SNIP{Hybrids-Paper-Statements:thm:gml-u-consistent-2}{%
{\isasymlbrakk}\isaconst{gz{\isacharunderscore}{\kern0pt}fpmodel}\ \isavar{mem}\ \isavar{memp}\ \isavar{mpair}\ \isavar{muni}\ \isavar{mpow}\ \isavar{mrep}\ \isavar{msep}\ \isavar{momg}\ \isavar{mch}\ \isavar{gzh}\ \isavar{gzv}{\isacharsemicolon}{\kern0pt}\ \isaconst{gzf{\isacharunderscore}{\kern0pt}frm{\isachardot}{\kern0pt}gml{\isacharunderscore}{\kern0pt}psat}\ \isavar{mem}\ \isavar{{\isasymeta}}\ \isaconst{rga{\isachardot}{\kern0pt}gml{\isacharunderscore}{\kern0pt}uZ}\ \isaconst{True}{\isasymrbrakk}\ {\isasymLongrightarrow}\ {\isasymnot}\ \isaconst{gml{\isacharunderscore}{\kern0pt}uder}\ {\isacharparenleft}{\kern0pt}\isaconst{gmluJElEq}\ {\isacharbrackleft}{\kern0pt}{\isacharbrackright}{\kern0pt}\ \isaconst{gmluZero}\ {\isacharparenleft}{\kern0pt}\isaconst{gmluSuc}\ \isaconst{gmluZero}{\isacharparenright}{\kern0pt}\ \isaconst{gmluNat}{\isacharparenright}{\kern0pt}}%
}%
\SNIP{Hybrids-Paper-Statements:thm:gml-u-fin-consistent-0}{%
\isakeywordONE{thm}\isamarkupfalse%
\ gml{\isacharunderscore}{\kern0pt}u{\isacharunderscore}{\kern0pt}fin{\isacharunderscore}{\kern0pt}consistent%
\isanewline%
}%
\SNIP{Hybrids-Paper-Statements:thm:gml-u-fin-consistent-1}{%
\isa{{\isasymlbrakk}\isaconst{gz{\isacharunderscore}{\kern0pt}fpmodel{\isacharunderscore}{\kern0pt}core}\ \isavar{mem}\ \isavar{memp}\ \isavar{mpair}\ \isavar{muni}\ \isavar{mpow}\ \isavar{mrep}\ \isavar{msep}\ \isavar{momg}\ \isavar{mch}\ \isavar{gzh}\ \isavar{gzv}{\isacharsemicolon}{\kern0pt}\ \isaconst{gzf{\isacharunderscore}{\kern0pt}frm{\isachardot}{\kern0pt}gml{\isacharunderscore}{\kern0pt}psat}\ \isavar{mem}\ \isavar{{\isasymeta}}\ \isaconst{rga{\isachardot}{\kern0pt}gml{\isacharunderscore}{\kern0pt}uZF}\ \isaconst{True}{\isasymrbrakk}\ {\isasymLongrightarrow}\ {\isasymnot}\ \isaconst{gml{\isacharunderscore}{\kern0pt}uder{\isacharunderscore}{\kern0pt}fin}\ {\isacharparenleft}{\kern0pt}\isaconst{gmluJEl}\ {\isacharbrackleft}{\kern0pt}{\isacharbrackright}{\kern0pt}\ \isavar{c}\ {\isacharparenleft}{\kern0pt}\isaconst{gmluFin}\ {\isadigit{0}}{\isacharparenright}{\kern0pt}{\isacharparenright}{\kern0pt}}%
}%
\SNIP{Hybrids-Paper-Statements:thm:gmk-host-axioms-def-0}{%
\isakeywordONE{thm}\isamarkupfalse%
\ gmk{\isacharunderscore}{\kern0pt}host{\isacharunderscore}{\kern0pt}axioms{\isacharunderscore}{\kern0pt}def%
\isanewline%
}%
\SNIP{Hybrids-Paper-Statements:thm:gmk-host-axioms-def-1}{%
\isa{\isaconst{gmk{\isacharunderscore}{\kern0pt}host{\isacharunderscore}{\kern0pt}axioms}\ \isavar{ent}\ \isavar{adm}\ {\isasymequiv}\ {\isacharparenleft}{\kern0pt}{\isasymforall}\isabound{{\isasymsigma}}\ \isabound{X}{\isachardot}{\kern0pt}\ \isavar{adm}\ {\isacharparenleft}{\kern0pt}\isaconst{gms{\isacharunderscore}{\kern0pt}subT}\ \isabound{{\isasymsigma}}\ \isabound{X}{\isacharparenright}{\kern0pt}\ {\isacharequal}{\kern0pt}\ \isavar{adm}\ \isabound{X}{\isacharparenright}{\kern0pt}\ {\isasymand}\ {\isacharparenleft}{\kern0pt}{\isasymforall}\isabound{X}\ \isabound{{\isasymGamma}}\ \isabound{{\isasymrho}}\ \isabound{x}\ \isabound{x{\isacharprime}{\kern0pt}}\ \isabound{w}\ \isabound{{\isasymtau}}{\isachardot}{\kern0pt}\ \isavar{adm}\ \isabound{X}\ {\isasymlongrightarrow}\ \isaconst{rga{\isachardot}{\kern0pt}wfc}\ \isabound{{\isasymGamma}}\ {\isasymlongrightarrow}\ {\isacharparenleft}{\kern0pt}{\isasymforall}\isabound{e}{\isasymin}\isaconst{set}\ \isabound{{\isasymrho}}{\isachardot}{\kern0pt}\ \isavar{ent}\ \isabound{{\isasymGamma}}\ {\isacharparenleft}{\kern0pt}\isaconst{rga{\isachardot}{\kern0pt}trmNat}\ \isabound{e}{\isacharparenright}{\kern0pt}{\isacharparenright}{\kern0pt}\ {\isasymlongrightarrow}\ \isavar{ent}\ \isabound{{\isasymGamma}}\ {\isacharparenleft}{\kern0pt}\isaconst{rga{\isachardot}{\kern0pt}trmNat}\ \isabound{x}{\isacharparenright}{\kern0pt}\ {\isasymlongrightarrow}\ \isavar{ent}\ \isabound{{\isasymGamma}}\ {\isacharparenleft}{\kern0pt}\isaconst{rga{\isachardot}{\kern0pt}trmNat}\ \isabound{x{\isacharprime}{\kern0pt}}{\isacharparenright}{\kern0pt}\ {\isasymlongrightarrow}\ \isavar{ent}\ \isabound{{\isasymGamma}}\ {\isacharparenleft}{\kern0pt}\isaconst{rga{\isachardot}{\kern0pt}trmNat}\ \isabound{w}{\isacharparenright}{\kern0pt}\ {\isasymlongrightarrow}\ \isavar{ent}\ \isabound{{\isasymGamma}}\ {\isacharparenleft}{\kern0pt}\isaconst{rga{\isachardot}{\kern0pt}trmTypeBool}\ {\isacharparenleft}{\kern0pt}\isaconst{rga{\isachardot}{\kern0pt}gmk{\isacharunderscore}{\kern0pt}hyp}\ \isabound{X}\ \isabound{{\isasymtau}}\ \isabound{{\isasymrho}}\ \isabound{x}\ \isabound{x{\isacharprime}{\kern0pt}}\ \isabound{w}{\isacharparenright}{\kern0pt}{\isacharparenright}{\kern0pt}{\isacharparenright}{\kern0pt}}%
}%
\SNIP{Hybrids-Paper-Statements:thm:gml-derGF-True-0}{%
\isakeywordONE{thm}\isamarkupfalse%
\ gml{\isacharunderscore}{\kern0pt}derGF{\isacharunderscore}{\kern0pt}True%
\isanewline%
}%
\SNIP{Hybrids-Paper-Statements:thm:gml-derGF-True-1}{%
\isa{\isaconst{gml{\isacharunderscore}{\kern0pt}derGF}\ {\isacharparenleft}{\kern0pt}{\isasymlambda}{\isacharunderscore}{\kern0pt}{\isachardot}{\kern0pt}\ \isaconst{True}{\isacharparenright}{\kern0pt}\ \isavar{n}\ \isavar{J}\ {\isacharequal}{\kern0pt}\ \isaconst{gml{\isacharunderscore}{\kern0pt}derF}\ \isavar{n}\ \isavar{J}}%
}%
\SNIP{Hybrids-Paper-Statements:thm:gml-pos-0}{%
\isakeywordONE{thm}\isamarkupfalse%
\ gml{\isacharunderscore}{\kern0pt}pos{\isachardot}{\kern0pt}simps%
\isanewline%
}%
\SNIP{Hybrids-Paper-Statements:thm:gml-pos-1}{%
\isa{\isaconst{gml{\isacharunderscore}{\kern0pt}pos}\ \isaconst{gmlNat}\ {\isacharequal}{\kern0pt}\ \isaconst{True}\isasep\isanewline%
}%
\SNIP{Hybrids-Paper-Statements:thm:gml-pos-2}{%
\isaconst{gml{\isacharunderscore}{\kern0pt}pos}\ {\isacharparenleft}{\kern0pt}\isaconst{gmlFin}\ \isavar{n}{\isacharparenright}{\kern0pt}\ {\isacharequal}{\kern0pt}\ \isaconst{True}\isasep\isanewline%
}%
\SNIP{Hybrids-Paper-Statements:thm:gml-pos-3}{%
\isaconst{gml{\isacharunderscore}{\kern0pt}pos}\ {\isacharparenleft}{\kern0pt}\isaconst{gmlId}\ \isavar{A}\ \isavar{a}\ \isavar{b}{\isacharparenright}{\kern0pt}\ {\isacharequal}{\kern0pt}\ \isaconst{gml{\isacharunderscore}{\kern0pt}pos}\ \isavar{A}\isasep\isanewline%
}%
\SNIP{Hybrids-Paper-Statements:thm:gml-pos-4}{%
\isaconst{gml{\isacharunderscore}{\kern0pt}pos}\ {\isacharparenleft}{\kern0pt}\isaconst{gmlSig}\ \isavar{A}\ \isavar{B}{\isacharparenright}{\kern0pt}\ {\isacharequal}{\kern0pt}\ {\isacharparenleft}{\kern0pt}\isaconst{gml{\isacharunderscore}{\kern0pt}pos}\ \isavar{A}\ {\isasymand}\ \isaconst{gml{\isacharunderscore}{\kern0pt}pos}\ \isavar{B}{\isacharparenright}{\kern0pt}\isasep\isanewline%
}%
\SNIP{Hybrids-Paper-Statements:thm:gml-pos-5}{%
\isaconst{gml{\isacharunderscore}{\kern0pt}pos}\ {\isacharparenleft}{\kern0pt}\isaconst{gmlPlus}\ \isavar{A}\ \isavar{B}{\isacharparenright}{\kern0pt}\ {\isacharequal}{\kern0pt}\ {\isacharparenleft}{\kern0pt}\isaconst{gml{\isacharunderscore}{\kern0pt}pos}\ \isavar{A}\ {\isasymand}\ \isaconst{gml{\isacharunderscore}{\kern0pt}pos}\ \isavar{B}{\isacharparenright}{\kern0pt}\isasep\isanewline%
}%
\SNIP{Hybrids-Paper-Statements:thm:gml-pos-6}{%
\isaconst{gml{\isacharunderscore}{\kern0pt}pos}\ {\isacharparenleft}{\kern0pt}\isaconst{gmlPi}\ \isavar{A}\ \isavar{B}{\isacharparenright}{\kern0pt}\ {\isacharequal}{\kern0pt}\ \isaconst{False}}%
}%
\SNIP{Hybrids-Paper-Statements:thm:gma-host-def-0}{%
\isakeywordONE{thm}\isamarkupfalse%
\ gma{\isacharunderscore}{\kern0pt}host{\isacharunderscore}{\kern0pt}def%
\isanewline%
}%
\SNIP{Hybrids-Paper-Statements:thm:gma-host-def-1}{%
\isa{\isaconst{gma{\isacharunderscore}{\kern0pt}host}\ \isavar{ent}\ {\isasymequiv}\ \isaconst{gcalc{\isacharunderscore}{\kern0pt}strip}\ \isavar{ent}\ {\isasymand}\ \isaconst{gcalc{\isacharunderscore}{\kern0pt}ati}\ \isavar{ent}}%
}%
\SNIP{Hybrids-Paper-Statements:thm:gma-omhost-axioms-def-0}{%
\isakeywordONE{thm}\isamarkupfalse%
\ gma{\isacharunderscore}{\kern0pt}omhost{\isacharunderscore}{\kern0pt}axioms{\isacharunderscore}{\kern0pt}def%
\isanewline%
}%
\SNIP{Hybrids-Paper-Statements:thm:gma-omhost-axioms-def-1}{%
\isa{\isaconst{gma{\isacharunderscore}{\kern0pt}omhost{\isacharunderscore}{\kern0pt}axioms}\ \isavar{ent}\ {\isasymequiv}\ {\isasymforall}\isabound{c}{\isachardot}{\kern0pt}\ \isavar{ent}\ {\isasymemptyset}\ \isabound{c}\ {\isasymlongrightarrow}\ \isaconst{rga{\isachardot}{\kern0pt}omv}\ \isabound{c}\ {\isasymlbrace}\isaconst{True}{\isasymrbrace}}%
}%
\SNIP{Hybrids-Paper-Statements:thm:gpg-rimp-core-axioms-def-0}{%
\isakeywordONE{thm}\isamarkupfalse%
\ gpg{\isacharunderscore}{\kern0pt}rimp{\isacharunderscore}{\kern0pt}core{\isacharunderscore}{\kern0pt}axioms{\isacharunderscore}{\kern0pt}def%
\isanewline%
}%
\SNIP{Hybrids-Paper-Statements:thm:gpg-rimp-core-axioms-def-1}{%
\isa{\isaconst{gpg{\isacharunderscore}{\kern0pt}rimp{\isacharunderscore}{\kern0pt}core{\isacharunderscore}{\kern0pt}axioms}\ \isavar{ent}\ \isavar{imp{\isadigit{2}}{\isachardot}{\kern0pt}{\isadigit{0}}}\ {\isasymequiv}\ {\isacharparenleft}{\kern0pt}{\isasymforall}\isabound{a}\ \isabound{b}{\isachardot}{\kern0pt}\ \isaconst{rga{\isachardot}{\kern0pt}wft}\ {\isacharparenleft}{\kern0pt}\isavar{imp{\isadigit{2}}{\isachardot}{\kern0pt}{\isadigit{0}}}\ \isabound{a}\ \isabound{b}{\isacharparenright}{\kern0pt}\ {\isacharequal}{\kern0pt}\ {\isacharparenleft}{\kern0pt}\isaconst{rga{\isachardot}{\kern0pt}wft}\ \isabound{a}\ {\isasymand}\ \isaconst{rga{\isachardot}{\kern0pt}wft}\ \isabound{b}{\isacharparenright}{\kern0pt}{\isacharparenright}{\kern0pt}\ {\isasymand}\ {\isacharparenleft}{\kern0pt}{\isasymforall}\isabound{t}\ \isabound{a}\ \isabound{b}{\isachardot}{\kern0pt}\ \isaconst{rga{\isachardot}{\kern0pt}bsub}\ \isabound{t}\ {\isacharparenleft}{\kern0pt}\isavar{imp{\isadigit{2}}{\isachardot}{\kern0pt}{\isadigit{0}}}\ \isabound{a}\ \isabound{b}{\isacharparenright}{\kern0pt}\ {\isacharequal}{\kern0pt}\ \isavar{imp{\isadigit{2}}{\isachardot}{\kern0pt}{\isadigit{0}}}\ {\isacharparenleft}{\kern0pt}\isaconst{rga{\isachardot}{\kern0pt}bsub}\ \isabound{t}\ \isabound{a}{\isacharparenright}{\kern0pt}\ {\isacharparenleft}{\kern0pt}\isaconst{rga{\isachardot}{\kern0pt}bsub}\ \isabound{t}\ \isabound{b}{\isacharparenright}{\kern0pt}{\isacharparenright}{\kern0pt}\ {\isasymand}\ {\isacharparenleft}{\kern0pt}{\isasymforall}\isabound{{\isasymGamma}}\ \isabound{a}\ \isabound{b}{\isachardot}{\kern0pt}\ \isavar{ent}\ \isabound{{\isasymGamma}}\ {\isacharparenleft}{\kern0pt}\isavar{imp{\isadigit{2}}{\isachardot}{\kern0pt}{\isadigit{0}}}\ \isabound{a}\ \isabound{b}{\isacharparenright}{\kern0pt}\ {\isasymlongrightarrow}\ \isavar{ent}\ \isabound{{\isasymGamma}}\ \isabound{a}\ {\isasymlongrightarrow}\ \isavar{ent}\ \isabound{{\isasymGamma}}\ \isabound{b}{\isacharparenright}{\kern0pt}}%
}%
\SNIP{Hybrids-Paper-Statements:thm:gpg-rimp-axioms-def-0}{%
\isakeywordONE{thm}\isamarkupfalse%
\ gpg{\isacharunderscore}{\kern0pt}rimp{\isacharunderscore}{\kern0pt}axioms{\isacharunderscore}{\kern0pt}def%
\isanewline%
}%
\SNIP{Hybrids-Paper-Statements:thm:gpg-rimp-axioms-def-1}{%
\isa{\isaconst{gpg{\isacharunderscore}{\kern0pt}rimp{\isacharunderscore}{\kern0pt}axioms}\ \isavar{ent}\ \isavar{imp{\isadigit{2}}{\isachardot}{\kern0pt}{\isadigit{0}}}\ {\isasymequiv}\ {\isasymforall}\isabound{a}\ \isabound{{\isasymGamma}}\ \isabound{b}{\isachardot}{\kern0pt}\ \isaconst{rga{\isachardot}{\kern0pt}wft}\ \isabound{a}\ {\isasymlongrightarrow}\ \isavar{ent}\ {\isacharparenleft}{\kern0pt}\isabound{a}\ {\isasymtriangleright}\ \isabound{{\isasymGamma}}{\isacharparenright}{\kern0pt}\ \isabound{b}\ {\isasymlongrightarrow}\ \isavar{ent}\ \isabound{{\isasymGamma}}\ {\isacharparenleft}{\kern0pt}\isavar{imp{\isadigit{2}}{\isachardot}{\kern0pt}{\isadigit{0}}}\ \isabound{a}\ \isabound{b}{\isacharparenright}{\kern0pt}}%
}%
\SNIP{Hybrids-Paper-Statements:thm:gml-phi-no-neg-id-0}{%
\isakeywordONE{thm}\isamarkupfalse%
\ gml{\isacharunderscore}{\kern0pt}phi{\isacharunderscore}{\kern0pt}no{\isacharunderscore}{\kern0pt}neg{\isacharunderscore}{\kern0pt}id%
\isanewline%
}%
\SNIP{Hybrids-Paper-Statements:thm:gml-phi-no-neg-id-1}{%
\isa{{\isasymnot}\ \isaconst{gml{\isacharunderscore}{\kern0pt}derF}\ \isavar{n}\ {\isacharparenleft}{\kern0pt}\isaconst{JEl}\ {\isacharbrackleft}{\kern0pt}{\isacharbrackright}{\kern0pt}\ \isavar{c}\ {\isacharparenleft}{\kern0pt}\isaconst{gmlPi}\ {\isacharparenleft}{\kern0pt}\isaconst{gmlId}\ \isavar{A}\ \isavar{a}\ \isavar{b}{\isacharparenright}{\kern0pt}\ {\isacharparenleft}{\kern0pt}\isaconst{gmlFin}\ {\isadigit{0}}{\isacharparenright}{\kern0pt}{\isacharparenright}{\kern0pt}{\isacharparenright}{\kern0pt}}%
}%
\SNIP{Hybrids-Paper-Statements:thm:gml-phi-peano4-0}{%
\isakeywordONE{thm}\isamarkupfalse%
\ gml{\isacharunderscore}{\kern0pt}phi{\isacharunderscore}{\kern0pt}peano{\isadigit{4}}%
\isanewline%
}%
\SNIP{Hybrids-Paper-Statements:thm:gml-phi-peano4-1}{%
\isa{{\isasymnot}\ \isaconst{gml{\isacharunderscore}{\kern0pt}der}\ {\isacharparenleft}{\kern0pt}\isaconst{JEl}\ {\isacharbrackleft}{\kern0pt}{\isacharbrackright}{\kern0pt}\ \isavar{p}\ {\isacharparenleft}{\kern0pt}\isaconst{gmlPi}\ \isaconst{gmlNat}\ {\isacharparenleft}{\kern0pt}\isaconst{gmlPi}\ {\isacharparenleft}{\kern0pt}\isaconst{gmlId}\ \isaconst{gmlNat}\ \isaconst{gmlZero}\ {\isacharparenleft}{\kern0pt}\isaconst{gmlSuc}\ {\isacharparenleft}{\kern0pt}\isaconst{gmlV}\ {\isadigit{0}}{\isacharparenright}{\kern0pt}{\isacharparenright}{\kern0pt}{\isacharparenright}{\kern0pt}\ {\isacharparenleft}{\kern0pt}\isaconst{gmlFin}\ {\isadigit{0}}{\isacharparenright}{\kern0pt}{\isacharparenright}{\kern0pt}{\isacharparenright}{\kern0pt}{\isacharparenright}{\kern0pt}}%
}%
\SNIP{Hybrids-Paper-Statements:thm:gml-phi-consistent-0}{%
\isakeywordONE{thm}\isamarkupfalse%
\ gml{\isacharunderscore}{\kern0pt}phi{\isacharunderscore}{\kern0pt}consistent%
\isanewline%
}%
\SNIP{Hybrids-Paper-Statements:thm:gml-phi-consistent-1}{%
\isa{{\isasymnot}\ \isaconst{gml{\isacharunderscore}{\kern0pt}derF}\ \isavar{n}\ {\isacharparenleft}{\kern0pt}\isaconst{JEl}\ {\isacharbrackleft}{\kern0pt}{\isacharbrackright}{\kern0pt}\ \isavar{c}\ {\isacharparenleft}{\kern0pt}\isaconst{gmlFin}\ {\isadigit{0}}{\isacharparenright}{\kern0pt}{\isacharparenright}{\kern0pt}}%
}%
\SNIP{Hybrids-Paper-Statements:thm:gms-phi-consistent-lax-0}{%
\isakeywordONE{thm}\isamarkupfalse%
\ gms{\isacharunderscore}{\kern0pt}phi{\isacharunderscore}{\kern0pt}consistent{\isacharunderscore}{\kern0pt}lax%
\isanewline%
}%
\SNIP{Hybrids-Paper-Statements:thm:gms-phi-consistent-lax-1}{%
\isa{{\isasymnot}\ \isaconst{gms{\isacharunderscore}{\kern0pt}der{\isacharunderscore}{\kern0pt}noU}\ {\isacharparenleft}{\kern0pt}\isaconst{gmsJEl}\ {\isacharbrackleft}{\kern0pt}{\isacharbrackright}{\kern0pt}\ \isavar{c}\ {\isacharparenleft}{\kern0pt}\isaconst{gmsFin}\ {\isadigit{0}}{\isacharparenright}{\kern0pt}{\isacharparenright}{\kern0pt}}%
}%
\SNIP{Hybrids-Paper-Statements:thm:gms-phi-consistent-strict-0}{%
\isakeywordONE{thm}\isamarkupfalse%
\ gms{\isacharunderscore}{\kern0pt}phi{\isacharunderscore}{\kern0pt}consistent{\isacharunderscore}{\kern0pt}strict%
\isanewline%
}%
\SNIP{Hybrids-Paper-Statements:thm:gms-phi-consistent-strict-1}{%
\isa{{\isasymnot}\ \isaconst{gms{\isacharunderscore}{\kern0pt}jEl}\ \isaconst{False}\ {\isacharbrackleft}{\kern0pt}{\isacharbrackright}{\kern0pt}\ \isavar{c}\ {\isacharparenleft}{\kern0pt}\isaconst{gmsFin}\ {\isadigit{0}}{\isacharparenright}{\kern0pt}}%
}%
\SNIP{Hybrids-Paper-Statements:thm:gmsa-phi-consistent-0}{%
\isakeywordONE{thm}\isamarkupfalse%
\ gmsa{\isacharunderscore}{\kern0pt}phi{\isacharunderscore}{\kern0pt}consistent%
\isanewline%
}%
\SNIP{Hybrids-Paper-Statements:thm:gmsa-phi-consistent-1}{%
\isa{{\isasymnot}\ \isaconst{gmsa{\isacharunderscore}{\kern0pt}jEl}\ \isaconst{False}\ {\isacharbrackleft}{\kern0pt}{\isacharbrackright}{\kern0pt}\ \isavar{c}\ {\isacharparenleft}{\kern0pt}\isaconst{gmsaFin}\ {\isadigit{0}}{\isacharparenright}{\kern0pt}}%
}%
\SNIP{Hybrids-Paper-Statements:thm:gms-phi-no-neg-id-lax-0}{%
\isakeywordONE{thm}\isamarkupfalse%
\ gms{\isacharunderscore}{\kern0pt}phi{\isacharunderscore}{\kern0pt}no{\isacharunderscore}{\kern0pt}neg{\isacharunderscore}{\kern0pt}id{\isacharunderscore}{\kern0pt}lax%
\isanewline%
}%
\SNIP{Hybrids-Paper-Statements:thm:gms-phi-no-neg-id-lax-1}{%
\isa{{\isasymnot}\ \isaconst{gms{\isacharunderscore}{\kern0pt}der{\isacharunderscore}{\kern0pt}noU}\ {\isacharparenleft}{\kern0pt}\isaconst{gmsJEl}\ {\isacharbrackleft}{\kern0pt}{\isacharbrackright}{\kern0pt}\ \isavar{c}\ {\isacharparenleft}{\kern0pt}\isaconst{gmsPi}\ {\isacharparenleft}{\kern0pt}\isaconst{gmsId}\ \isavar{A}\ \isavar{a}\ \isavar{b}{\isacharparenright}{\kern0pt}\ {\isacharparenleft}{\kern0pt}\isaconst{gmsFin}\ {\isadigit{0}}{\isacharparenright}{\kern0pt}{\isacharparenright}{\kern0pt}{\isacharparenright}{\kern0pt}}%
}%
\SNIP{Hybrids-Paper-Statements:thm:gms-phi-no-neg-id-strict-0}{%
\isakeywordONE{thm}\isamarkupfalse%
\ gms{\isacharunderscore}{\kern0pt}phi{\isacharunderscore}{\kern0pt}no{\isacharunderscore}{\kern0pt}neg{\isacharunderscore}{\kern0pt}id{\isacharunderscore}{\kern0pt}strict%
\isanewline%
}%
\SNIP{Hybrids-Paper-Statements:thm:gms-phi-no-neg-id-strict-1}{%
\isa{{\isasymnot}\ \isaconst{gms{\isacharunderscore}{\kern0pt}jEl}\ \isaconst{False}\ {\isacharbrackleft}{\kern0pt}{\isacharbrackright}{\kern0pt}\ \isavar{c}\ {\isacharparenleft}{\kern0pt}\isaconst{gmsPi}\ {\isacharparenleft}{\kern0pt}\isaconst{gmsId}\ \isavar{A}\ \isavar{a}\ \isavar{b}{\isacharparenright}{\kern0pt}\ {\isacharparenleft}{\kern0pt}\isaconst{gmsFin}\ {\isadigit{0}}{\isacharparenright}{\kern0pt}{\isacharparenright}{\kern0pt}}%
}%
\SNIP{Hybrids-Paper-Statements:thm:gmsa-phi-no-neg-id-0}{%
\isakeywordONE{thm}\isamarkupfalse%
\ gmsa{\isacharunderscore}{\kern0pt}phi{\isacharunderscore}{\kern0pt}no{\isacharunderscore}{\kern0pt}neg{\isacharunderscore}{\kern0pt}id%
\isanewline%
}%
\SNIP{Hybrids-Paper-Statements:thm:gmsa-phi-no-neg-id-1}{%
\isa{{\isasymnot}\ \isaconst{gmsa{\isacharunderscore}{\kern0pt}jEl}\ \isaconst{False}\ {\isacharbrackleft}{\kern0pt}{\isacharbrackright}{\kern0pt}\ \isavar{c}\ {\isacharparenleft}{\kern0pt}\isaconst{gmsaPi}\ {\isacharparenleft}{\kern0pt}\isaconst{gmsaId}\ \isavar{A}\ \isavar{a}\ \isavar{b}{\isacharparenright}{\kern0pt}\ {\isacharparenleft}{\kern0pt}\isaconst{gmsaFin}\ {\isadigit{0}}{\isacharparenright}{\kern0pt}{\isacharparenright}{\kern0pt}}%
}%
\SNIP{Hybrids-Paper-Statements:thm:gms-phi-peano4-lax-0}{%
\isakeywordONE{thm}\isamarkupfalse%
\ gms{\isacharunderscore}{\kern0pt}phi{\isacharunderscore}{\kern0pt}peano{\isadigit{4}}{\isacharunderscore}{\kern0pt}lax%
\isanewline%
}%
\SNIP{Hybrids-Paper-Statements:thm:gms-phi-peano4-lax-1}{%
\isa{{\isasymnot}\ \isaconst{gms{\isacharunderscore}{\kern0pt}der{\isacharunderscore}{\kern0pt}noU}\ {\isacharparenleft}{\kern0pt}\isaconst{gmsJEl}\ {\isacharbrackleft}{\kern0pt}{\isacharbrackright}{\kern0pt}\ \isavar{p}\ {\isacharparenleft}{\kern0pt}\isaconst{gmsPi}\ \isaconst{gmsNat}\ {\isacharparenleft}{\kern0pt}\isaconst{gmsPi}\ {\isacharparenleft}{\kern0pt}\isaconst{gmsId}\ \isaconst{gmsNat}\ \isaconst{gmsZero}\ {\isacharparenleft}{\kern0pt}\isaconst{gmsSuc}\ {\isacharparenleft}{\kern0pt}\isaconst{gmsV}\ {\isadigit{0}}{\isacharparenright}{\kern0pt}{\isacharparenright}{\kern0pt}{\isacharparenright}{\kern0pt}\ {\isacharparenleft}{\kern0pt}\isaconst{gmsFin}\ {\isadigit{0}}{\isacharparenright}{\kern0pt}{\isacharparenright}{\kern0pt}{\isacharparenright}{\kern0pt}{\isacharparenright}{\kern0pt}}%
}%
\SNIP{Hybrids-Paper-Statements:thm:gms-phi-peano4-strict-0}{%
\isakeywordONE{thm}\isamarkupfalse%
\ gms{\isacharunderscore}{\kern0pt}phi{\isacharunderscore}{\kern0pt}peano{\isadigit{4}}{\isacharunderscore}{\kern0pt}strict%
\isanewline%
}%
\SNIP{Hybrids-Paper-Statements:thm:gms-phi-peano4-strict-1}{%
\isa{{\isasymnot}\ \isaconst{gms{\isacharunderscore}{\kern0pt}jEl}\ \isaconst{False}\ {\isacharbrackleft}{\kern0pt}{\isacharbrackright}{\kern0pt}\ \isavar{p}\ {\isacharparenleft}{\kern0pt}\isaconst{gmsPi}\ \isaconst{gmsNat}\ {\isacharparenleft}{\kern0pt}\isaconst{gmsPi}\ {\isacharparenleft}{\kern0pt}\isaconst{gmsId}\ \isaconst{gmsNat}\ \isaconst{gmsZero}\ {\isacharparenleft}{\kern0pt}\isaconst{gmsSuc}\ {\isacharparenleft}{\kern0pt}\isaconst{gmsV}\ {\isadigit{0}}{\isacharparenright}{\kern0pt}{\isacharparenright}{\kern0pt}{\isacharparenright}{\kern0pt}\ {\isacharparenleft}{\kern0pt}\isaconst{gmsFin}\ {\isadigit{0}}{\isacharparenright}{\kern0pt}{\isacharparenright}{\kern0pt}{\isacharparenright}{\kern0pt}}%
}%
\SNIP{Hybrids-Paper-Statements:thm:gmsa-phi-peano4-0}{%
\isakeywordONE{thm}\isamarkupfalse%
\ gmsa{\isacharunderscore}{\kern0pt}phi{\isacharunderscore}{\kern0pt}peano{\isadigit{4}}%
\isanewline%
}%
\SNIP{Hybrids-Paper-Statements:thm:gmsa-phi-peano4-1}{%
\isa{{\isasymnot}\ \isaconst{gmsa{\isacharunderscore}{\kern0pt}jEl}\ \isaconst{False}\ {\isacharbrackleft}{\kern0pt}{\isacharbrackright}{\kern0pt}\ \isavar{p}\ {\isacharparenleft}{\kern0pt}\isaconst{gmsaPi}\ \isaconst{gmsaNat}\ {\isacharparenleft}{\kern0pt}\isaconst{gmsaPi}\ {\isacharparenleft}{\kern0pt}\isaconst{gmsaId}\ \isaconst{gmsaNat}\ \isaconst{gmsaZero}\ {\isacharparenleft}{\kern0pt}\isaconst{gmsaSuc}\ {\isacharparenleft}{\kern0pt}\isaconst{gmsaV}\ {\isadigit{0}}{\isacharparenright}{\kern0pt}{\isacharparenright}{\kern0pt}{\isacharparenright}{\kern0pt}\ {\isacharparenleft}{\kern0pt}\isaconst{gmsaFin}\ {\isadigit{0}}{\isacharparenright}{\kern0pt}{\isacharparenright}{\kern0pt}{\isacharparenright}{\kern0pt}}%
}%
\SNIP{Hybrids-Paper-Statements:thm:gtm-st-0}{%
\isakeywordONE{thm}\isamarkupfalse%
\ gtm{\isacharunderscore}{\kern0pt}st{\isachardot}{\kern0pt}intros%
\isanewline%
}%
\SNIP{Hybrids-Paper-Statements:thm:gtm-st-1}{%
\isa{\isaconst{gtm{\isacharunderscore}{\kern0pt}st}\ {\isacharparenleft}{\kern0pt}\isaconst{gmsApp}\ {\isacharparenleft}{\kern0pt}\isaconst{gmsLam}\ \isavar{b}{\isacharparenright}{\kern0pt}\ \isavar{a}{\isacharparenright}{\kern0pt}\ {\isacharparenleft}{\kern0pt}\isaconst{gms{\isacharunderscore}{\kern0pt}subO}\ {\isacharparenleft}{\kern0pt}\isaconst{case{\isacharunderscore}{\kern0pt}nat}\ \isavar{a}\ \isaconst{gmsV}{\isacharparenright}{\kern0pt}\ \isavar{b}{\isacharparenright}{\kern0pt}\isasep\isanewline%
}%
\SNIP{Hybrids-Paper-Statements:thm:gtm-st-2}{%
\isaconst{gtm{\isacharunderscore}{\kern0pt}st}\ {\isacharparenleft}{\kern0pt}\isaconst{gmsE}\ {\isacharparenleft}{\kern0pt}\isaconst{gmsPair}\ \isavar{a}\ \isavar{b}{\isacharparenright}{\kern0pt}\ \isavar{d}{\isacharparenright}{\kern0pt}\ {\isacharparenleft}{\kern0pt}\isaconst{gms{\isacharunderscore}{\kern0pt}subO}\ {\isacharparenleft}{\kern0pt}\isaconst{case{\isacharunderscore}{\kern0pt}nat}\ \isavar{b}\ {\isacharparenleft}{\kern0pt}\isaconst{case{\isacharunderscore}{\kern0pt}nat}\ \isavar{a}\ \isaconst{gmsV}{\isacharparenright}{\kern0pt}{\isacharparenright}{\kern0pt}\ \isavar{d}{\isacharparenright}{\kern0pt}\isasep\isanewline%
}%
\SNIP{Hybrids-Paper-Statements:thm:gtm-st-3}{%
\isaconst{gtm{\isacharunderscore}{\kern0pt}st}\ {\isacharparenleft}{\kern0pt}\isaconst{gmsD}\ {\isacharparenleft}{\kern0pt}\isaconst{gmsInl}\ \isavar{a}{\isacharparenright}{\kern0pt}\ \isavar{d}\ \isavar{e}{\isacharparenright}{\kern0pt}\ {\isacharparenleft}{\kern0pt}\isaconst{gms{\isacharunderscore}{\kern0pt}subO}\ {\isacharparenleft}{\kern0pt}\isaconst{case{\isacharunderscore}{\kern0pt}nat}\ \isavar{a}\ \isaconst{gmsV}{\isacharparenright}{\kern0pt}\ \isavar{d}{\isacharparenright}{\kern0pt}\isasep\isanewline%
}%
\SNIP{Hybrids-Paper-Statements:thm:gtm-st-4}{%
\isaconst{gtm{\isacharunderscore}{\kern0pt}st}\ {\isacharparenleft}{\kern0pt}\isaconst{gmsD}\ {\isacharparenleft}{\kern0pt}\isaconst{gmsInr}\ \isavar{a}{\isacharparenright}{\kern0pt}\ \isavar{d}\ \isavar{e}{\isacharparenright}{\kern0pt}\ {\isacharparenleft}{\kern0pt}\isaconst{gms{\isacharunderscore}{\kern0pt}subO}\ {\isacharparenleft}{\kern0pt}\isaconst{case{\isacharunderscore}{\kern0pt}nat}\ \isavar{a}\ \isaconst{gmsV}{\isacharparenright}{\kern0pt}\ \isavar{e}{\isacharparenright}{\kern0pt}\isasep\isanewline%
}%
\SNIP{Hybrids-Paper-Statements:thm:gtm-st-5}{%
\isavar{j}\ {\isacharless}{\kern0pt}\ \isaconst{length}\ \isavar{xs}\ {\isasymLongrightarrow}\ \isaconst{gtm{\isacharunderscore}{\kern0pt}st}\ {\isacharparenleft}{\kern0pt}\isaconst{gmsFinRec}\ \isavar{n}\ {\isacharparenleft}{\kern0pt}\isaconst{gmsFinEl}\ \isavar{n{\isacharprime}{\kern0pt}}\ \isavar{j}{\isacharparenright}{\kern0pt}\ \isavar{xs}{\isacharparenright}{\kern0pt}\ {\isacharparenleft}{\kern0pt}\isavar{xs}\ {\isacharbang}{\kern0pt}\ \isavar{j}{\isacharparenright}{\kern0pt}\isasep\isanewline%
}%
\SNIP{Hybrids-Paper-Statements:thm:gtm-st-6}{%
\isaconst{gtm{\isacharunderscore}{\kern0pt}st}\ {\isacharparenleft}{\kern0pt}\isaconst{gmsRec}\ \isaconst{gmsZero}\ \isavar{y}\ \isavar{z}{\isacharparenright}{\kern0pt}\ \isavar{y}\isasep\isanewline%
}%
\SNIP{Hybrids-Paper-Statements:thm:gtm-st-7}{%
\isaconst{gtm{\isacharunderscore}{\kern0pt}st}\ {\isacharparenleft}{\kern0pt}\isaconst{gmsRec}\ {\isacharparenleft}{\kern0pt}\isaconst{gmsSuc}\ \isavar{x}{\isacharparenright}{\kern0pt}\ \isavar{y}\ \isavar{z}{\isacharparenright}{\kern0pt}\ {\isacharparenleft}{\kern0pt}\isaconst{gms{\isacharunderscore}{\kern0pt}subO}\ {\isacharparenleft}{\kern0pt}\isaconst{case{\isacharunderscore}{\kern0pt}nat}\ {\isacharparenleft}{\kern0pt}\isaconst{gmsRec}\ \isavar{x}\ \isavar{y}\ \isavar{z}{\isacharparenright}{\kern0pt}\ {\isacharparenleft}{\kern0pt}\isaconst{case{\isacharunderscore}{\kern0pt}nat}\ \isavar{x}\ \isaconst{gmsV}{\isacharparenright}{\kern0pt}{\isacharparenright}{\kern0pt}\ \isavar{z}{\isacharparenright}{\kern0pt}\isasep\isanewline%
}%
\SNIP{Hybrids-Paper-Statements:thm:gtm-st-8}{%
\isaconst{gtm{\isacharunderscore}{\kern0pt}st}\ {\isacharparenleft}{\kern0pt}\isaconst{gmsJ}\ \isaconst{gmsRefl}\ \isavar{d}{\isacharparenright}{\kern0pt}\ \isavar{d}\isasep\isanewline%
}%
\SNIP{Hybrids-Paper-Statements:thm:gtm-st-9}{%
\isaconst{gtm{\isacharunderscore}{\kern0pt}st}\ \isavar{f}\ \isavar{f{\isacharprime}{\kern0pt}}\ {\isasymLongrightarrow}\ \isaconst{gtm{\isacharunderscore}{\kern0pt}st}\ {\isacharparenleft}{\kern0pt}\isaconst{gmsApp}\ \isavar{f}\ \isavar{a}{\isacharparenright}{\kern0pt}\ {\isacharparenleft}{\kern0pt}\isaconst{gmsApp}\ \isavar{f{\isacharprime}{\kern0pt}}\ \isavar{a}{\isacharparenright}{\kern0pt}\isasep\isanewline%
}%
\SNIP{Hybrids-Paper-Statements:thm:gtm-st-10}{%
\isaconst{gtm{\isacharunderscore}{\kern0pt}st}\ \isavar{c}\ \isavar{c{\isacharprime}{\kern0pt}}\ {\isasymLongrightarrow}\ \isaconst{gtm{\isacharunderscore}{\kern0pt}st}\ {\isacharparenleft}{\kern0pt}\isaconst{gmsE}\ \isavar{c}\ \isavar{d}{\isacharparenright}{\kern0pt}\ {\isacharparenleft}{\kern0pt}\isaconst{gmsE}\ \isavar{c{\isacharprime}{\kern0pt}}\ \isavar{d}{\isacharparenright}{\kern0pt}\isasep\isanewline%
}%
\SNIP{Hybrids-Paper-Statements:thm:gtm-st-11}{%
\isaconst{gtm{\isacharunderscore}{\kern0pt}st}\ \isavar{c}\ \isavar{c{\isacharprime}{\kern0pt}}\ {\isasymLongrightarrow}\ \isaconst{gtm{\isacharunderscore}{\kern0pt}st}\ {\isacharparenleft}{\kern0pt}\isaconst{gmsD}\ \isavar{c}\ \isavar{d}\ \isavar{e}{\isacharparenright}{\kern0pt}\ {\isacharparenleft}{\kern0pt}\isaconst{gmsD}\ \isavar{c{\isacharprime}{\kern0pt}}\ \isavar{d}\ \isavar{e}{\isacharparenright}{\kern0pt}\isasep\isanewline%
}%
\SNIP{Hybrids-Paper-Statements:thm:gtm-st-12}{%
\isaconst{gtm{\isacharunderscore}{\kern0pt}st}\ \isavar{c}\ \isavar{c{\isacharprime}{\kern0pt}}\ {\isasymLongrightarrow}\ \isaconst{gtm{\isacharunderscore}{\kern0pt}st}\ {\isacharparenleft}{\kern0pt}\isaconst{gmsFinRec}\ \isavar{n}\ \isavar{c}\ \isavar{xs}{\isacharparenright}{\kern0pt}\ {\isacharparenleft}{\kern0pt}\isaconst{gmsFinRec}\ \isavar{n}\ \isavar{c{\isacharprime}{\kern0pt}}\ \isavar{xs}{\isacharparenright}{\kern0pt}\isasep\isanewline%
}%
\SNIP{Hybrids-Paper-Statements:thm:gtm-st-13}{%
\isaconst{gtm{\isacharunderscore}{\kern0pt}st}\ \isavar{c}\ \isavar{c{\isacharprime}{\kern0pt}}\ {\isasymLongrightarrow}\ \isaconst{gtm{\isacharunderscore}{\kern0pt}st}\ {\isacharparenleft}{\kern0pt}\isaconst{gmsRec}\ \isavar{c}\ \isavar{y}\ \isavar{z}{\isacharparenright}{\kern0pt}\ {\isacharparenleft}{\kern0pt}\isaconst{gmsRec}\ \isavar{c{\isacharprime}{\kern0pt}}\ \isavar{y}\ \isavar{z}{\isacharparenright}{\kern0pt}\isasep\isanewline%
}%
\SNIP{Hybrids-Paper-Statements:thm:gtm-st-14}{%
\isaconst{gtm{\isacharunderscore}{\kern0pt}st}\ \isavar{c}\ \isavar{c{\isacharprime}{\kern0pt}}\ {\isasymLongrightarrow}\ \isaconst{gtm{\isacharunderscore}{\kern0pt}st}\ {\isacharparenleft}{\kern0pt}\isaconst{gmsJ}\ \isavar{c}\ \isavar{d}{\isacharparenright}{\kern0pt}\ {\isacharparenleft}{\kern0pt}\isaconst{gmsJ}\ \isavar{c{\isacharprime}{\kern0pt}}\ \isavar{d}{\isacharparenright}{\kern0pt}}%
}%
\SNIP{Hybrids-Paper-Statements:thm:gtm-nv-0}{%
\isakeywordONE{thm}\isamarkupfalse%
\ gtm{\isacharunderscore}{\kern0pt}nv{\isachardot}{\kern0pt}intros%
\isanewline%
}%
\SNIP{Hybrids-Paper-Statements:thm:gtm-nv-1}{%
\isa{\isaconst{gtm{\isacharunderscore}{\kern0pt}red}\ \isavar{c}\ \isaconst{gmsZero}\ {\isasymLongrightarrow}\ \isaconst{gtm{\isacharunderscore}{\kern0pt}nv}\ \isavar{c}\ {\isadigit{0}}\isasep\isanewline%
}%
\SNIP{Hybrids-Paper-Statements:thm:gtm-nv-2}{%
{\isasymlbrakk}\isaconst{gtm{\isacharunderscore}{\kern0pt}red}\ \isavar{c}\ {\isacharparenleft}{\kern0pt}\isaconst{gmsSuc}\ \isavar{u}{\isacharparenright}{\kern0pt}{\isacharsemicolon}{\kern0pt}\ \isaconst{gtm{\isacharunderscore}{\kern0pt}nv}\ \isavar{u}\ \isavar{k}{\isasymrbrakk}\ {\isasymLongrightarrow}\ \isaconst{gtm{\isacharunderscore}{\kern0pt}nv}\ \isavar{c}\ {\isacharparenleft}{\kern0pt}\isaconst{Suc}\ \isavar{k}{\isacharparenright}{\kern0pt}}%
}%
\SNIP{Hybrids-Paper-Statements:thm:gtm-gst-0}{%
\isakeywordONE{thm}\isamarkupfalse%
\ gtm{\isacharunderscore}{\kern0pt}gst{\isachardot}{\kern0pt}intros%
\isanewline%
}%
\SNIP{Hybrids-Paper-Statements:thm:gtm-gst-1}{%
\isa{\isaconst{gtm{\isacharunderscore}{\kern0pt}gst}\ {\isacharparenleft}{\kern0pt}\isaconst{gmlApp}\ {\isacharparenleft}{\kern0pt}\isaconst{gmlLam}\ \isavar{A}\ \isavar{b}{\isacharparenright}{\kern0pt}\ \isavar{a}{\isacharparenright}{\kern0pt}\ {\isacharparenleft}{\kern0pt}\isaconst{gml{\isacharunderscore}{\kern0pt}instO}\ \isavar{a}\ \isavar{b}{\isacharparenright}{\kern0pt}\isasep\isanewline%
}%
\SNIP{Hybrids-Paper-Statements:thm:gtm-gst-2}{%
\isaconst{gtm{\isacharunderscore}{\kern0pt}gst}\ {\isacharparenleft}{\kern0pt}\isaconst{gmlSpl}\ \isavar{C}\ \isavar{d}\ {\isacharparenleft}{\kern0pt}\isaconst{gmlPair}\ \isavar{a}\ \isavar{b}{\isacharparenright}{\kern0pt}{\isacharparenright}{\kern0pt}\ {\isacharparenleft}{\kern0pt}\isaconst{gml{\isacharunderscore}{\kern0pt}inst{\isadigit{2}}O}\ \isavar{a}\ \isavar{b}\ \isavar{d}{\isacharparenright}{\kern0pt}\isasep\isanewline%
}%
\SNIP{Hybrids-Paper-Statements:thm:gtm-gst-3}{%
\isaconst{gtm{\isacharunderscore}{\kern0pt}gst}\ {\isacharparenleft}{\kern0pt}\isaconst{gmlCase}\ \isavar{C}\ \isavar{d}\ \isavar{e}\ {\isacharparenleft}{\kern0pt}\isaconst{gmlInl}\ \isavar{a}{\isacharparenright}{\kern0pt}{\isacharparenright}{\kern0pt}\ {\isacharparenleft}{\kern0pt}\isaconst{gml{\isacharunderscore}{\kern0pt}instO}\ \isavar{a}\ \isavar{d}{\isacharparenright}{\kern0pt}\isasep\isanewline%
}%
\SNIP{Hybrids-Paper-Statements:thm:gtm-gst-4}{%
\isaconst{gtm{\isacharunderscore}{\kern0pt}gst}\ {\isacharparenleft}{\kern0pt}\isaconst{gmlCase}\ \isavar{C}\ \isavar{d}\ \isavar{e}\ {\isacharparenleft}{\kern0pt}\isaconst{gmlInr}\ \isavar{a}{\isacharparenright}{\kern0pt}{\isacharparenright}{\kern0pt}\ {\isacharparenleft}{\kern0pt}\isaconst{gml{\isacharunderscore}{\kern0pt}instO}\ \isavar{a}\ \isavar{e}{\isacharparenright}{\kern0pt}\isasep\isanewline%
}%
\SNIP{Hybrids-Paper-Statements:thm:gtm-gst-5}{%
\isavar{j}\ {\isacharless}{\kern0pt}\ \isaconst{length}\ \isavar{cs}\ {\isasymLongrightarrow}\ \isaconst{gtm{\isacharunderscore}{\kern0pt}gst}\ {\isacharparenleft}{\kern0pt}\isaconst{gmlFinRec}\ \isavar{k}\ \isavar{C}\ \isavar{cs}\ {\isacharparenleft}{\kern0pt}\isaconst{gmlFinEl}\ \isavar{k{\isacharprime}{\kern0pt}}\ \isavar{j}{\isacharparenright}{\kern0pt}{\isacharparenright}{\kern0pt}\ {\isacharparenleft}{\kern0pt}\isavar{cs}\ {\isacharbang}{\kern0pt}\ \isavar{j}{\isacharparenright}{\kern0pt}\isasep\isanewline%
}%
\SNIP{Hybrids-Paper-Statements:thm:gtm-gst-6}{%
\isaconst{gtm{\isacharunderscore}{\kern0pt}gst}\ {\isacharparenleft}{\kern0pt}\isaconst{gmlRec}\ \isavar{C}\ \isavar{z}\ \isavar{s}\ \isaconst{gmlZero}{\isacharparenright}{\kern0pt}\ \isavar{z}\isasep\isanewline%
}%
\SNIP{Hybrids-Paper-Statements:thm:gtm-gst-7}{%
\isaconst{gtm{\isacharunderscore}{\kern0pt}gst}\ {\isacharparenleft}{\kern0pt}\isaconst{gmlRec}\ \isavar{C}\ \isavar{z}\ \isavar{s}\ {\isacharparenleft}{\kern0pt}\isaconst{gmlSuc}\ \isavar{n}{\isacharparenright}{\kern0pt}{\isacharparenright}{\kern0pt}\ {\isacharparenleft}{\kern0pt}\isaconst{gml{\isacharunderscore}{\kern0pt}inst{\isadigit{2}}O}\ \isavar{n}\ {\isacharparenleft}{\kern0pt}\isaconst{gmlRec}\ \isavar{C}\ \isavar{z}\ \isavar{s}\ \isavar{n}{\isacharparenright}{\kern0pt}\ \isavar{s}{\isacharparenright}{\kern0pt}\isasep\isanewline%
}%
\SNIP{Hybrids-Paper-Statements:thm:gtm-gst-8}{%
\isaconst{gtm{\isacharunderscore}{\kern0pt}gst}\ \isavar{f}\ \isavar{f{\isacharprime}{\kern0pt}}\ {\isasymLongrightarrow}\ \isaconst{gtm{\isacharunderscore}{\kern0pt}gst}\ {\isacharparenleft}{\kern0pt}\isaconst{gmlApp}\ \isavar{f}\ \isavar{a}{\isacharparenright}{\kern0pt}\ {\isacharparenleft}{\kern0pt}\isaconst{gmlApp}\ \isavar{f{\isacharprime}{\kern0pt}}\ \isavar{a}{\isacharparenright}{\kern0pt}\isasep\isanewline%
}%
\SNIP{Hybrids-Paper-Statements:thm:gtm-gst-9}{%
\isaconst{gtm{\isacharunderscore}{\kern0pt}gst}\ \isavar{c}\ \isavar{c{\isacharprime}{\kern0pt}}\ {\isasymLongrightarrow}\ \isaconst{gtm{\isacharunderscore}{\kern0pt}gst}\ {\isacharparenleft}{\kern0pt}\isaconst{gmlSpl}\ \isavar{C}\ \isavar{d}\ \isavar{c}{\isacharparenright}{\kern0pt}\ {\isacharparenleft}{\kern0pt}\isaconst{gmlSpl}\ \isavar{C}\ \isavar{d}\ \isavar{c{\isacharprime}{\kern0pt}}{\isacharparenright}{\kern0pt}\isasep\isanewline%
}%
\SNIP{Hybrids-Paper-Statements:thm:gtm-gst-10}{%
\isaconst{gtm{\isacharunderscore}{\kern0pt}gst}\ \isavar{c}\ \isavar{c{\isacharprime}{\kern0pt}}\ {\isasymLongrightarrow}\ \isaconst{gtm{\isacharunderscore}{\kern0pt}gst}\ {\isacharparenleft}{\kern0pt}\isaconst{gmlCase}\ \isavar{C}\ \isavar{d}\ \isavar{e}\ \isavar{c}{\isacharparenright}{\kern0pt}\ {\isacharparenleft}{\kern0pt}\isaconst{gmlCase}\ \isavar{C}\ \isavar{d}\ \isavar{e}\ \isavar{c{\isacharprime}{\kern0pt}}{\isacharparenright}{\kern0pt}\isasep\isanewline%
}%
\SNIP{Hybrids-Paper-Statements:thm:gtm-gst-11}{%
\isaconst{gtm{\isacharunderscore}{\kern0pt}gst}\ \isavar{c}\ \isavar{c{\isacharprime}{\kern0pt}}\ {\isasymLongrightarrow}\ \isaconst{gtm{\isacharunderscore}{\kern0pt}gst}\ {\isacharparenleft}{\kern0pt}\isaconst{gmlFinRec}\ \isavar{k}\ \isavar{C}\ \isavar{cs}\ \isavar{c}{\isacharparenright}{\kern0pt}\ {\isacharparenleft}{\kern0pt}\isaconst{gmlFinRec}\ \isavar{k}\ \isavar{C}\ \isavar{cs}\ \isavar{c{\isacharprime}{\kern0pt}}{\isacharparenright}{\kern0pt}\isasep\isanewline%
}%
\SNIP{Hybrids-Paper-Statements:thm:gtm-gst-12}{%
\isaconst{gtm{\isacharunderscore}{\kern0pt}gst}\ \isavar{c}\ \isavar{c{\isacharprime}{\kern0pt}}\ {\isasymLongrightarrow}\ \isaconst{gtm{\isacharunderscore}{\kern0pt}gst}\ {\isacharparenleft}{\kern0pt}\isaconst{gmlRec}\ \isavar{C}\ \isavar{z}\ \isavar{s}\ \isavar{c}{\isacharparenright}{\kern0pt}\ {\isacharparenleft}{\kern0pt}\isaconst{gmlRec}\ \isavar{C}\ \isavar{z}\ \isavar{s}\ \isavar{c{\isacharprime}{\kern0pt}}{\isacharparenright}{\kern0pt}}%
}%
\SNIP{Hybrids-Paper-Statements:thm:gtm-gstS-0}{%
\isakeywordONE{thm}\isamarkupfalse%
\ gtm{\isacharunderscore}{\kern0pt}gstS{\isachardot}{\kern0pt}intros%
\isanewline%
}%
\SNIP{Hybrids-Paper-Statements:thm:gtm-gstS-1}{%
\isa{\isaconst{gtm{\isacharunderscore}{\kern0pt}gst}\ \isavar{a}\ \isavar{b}\ {\isasymLongrightarrow}\ \isaconst{gtm{\isacharunderscore}{\kern0pt}gstS}\ \isavar{a}\ \isavar{b}\isasep\isanewline%
}%
\SNIP{Hybrids-Paper-Statements:thm:gtm-gstS-2}{%
\isaconst{gtm{\isacharunderscore}{\kern0pt}gstS}\ \isavar{a}\ \isavar{b}\ {\isasymLongrightarrow}\ \isaconst{gtm{\isacharunderscore}{\kern0pt}gstS}\ {\isacharparenleft}{\kern0pt}\isaconst{gmlSuc}\ \isavar{a}{\isacharparenright}{\kern0pt}\ {\isacharparenleft}{\kern0pt}\isaconst{gmlSuc}\ \isavar{b}{\isacharparenright}{\kern0pt}}%
}%
\SNIP{Hybrids-Paper-Statements:thm:gtm-gnv-0}{%
\isakeywordONE{thm}\isamarkupfalse%
\ gtm{\isacharunderscore}{\kern0pt}gnv{\isachardot}{\kern0pt}intros%
\isanewline%
}%
\SNIP{Hybrids-Paper-Statements:thm:gtm-gnv-1}{%
\isa{\isaconst{gtm{\isacharunderscore}{\kern0pt}gred}\ \isavar{c}\ \isaconst{gmlZero}\ {\isasymLongrightarrow}\ \isaconst{gtm{\isacharunderscore}{\kern0pt}gnv}\ \isavar{c}\ {\isadigit{0}}\isasep\isanewline%
}%
\SNIP{Hybrids-Paper-Statements:thm:gtm-gnv-2}{%
{\isasymlbrakk}\isaconst{gtm{\isacharunderscore}{\kern0pt}gred}\ \isavar{c}\ {\isacharparenleft}{\kern0pt}\isaconst{gmlSuc}\ \isavar{u}{\isacharparenright}{\kern0pt}{\isacharsemicolon}{\kern0pt}\ \isaconst{gtm{\isacharunderscore}{\kern0pt}gnv}\ \isavar{u}\ \isavar{k}{\isasymrbrakk}\ {\isasymLongrightarrow}\ \isaconst{gtm{\isacharunderscore}{\kern0pt}gnv}\ \isavar{c}\ {\isacharparenleft}{\kern0pt}\isaconst{Suc}\ \isavar{k}{\isacharparenright}{\kern0pt}}%
}%
\SNIP{Hybrids-Paper-Statements:thm:gtm-num-0}{%
\isakeywordONE{thm}\isamarkupfalse%
\ gtm{\isacharunderscore}{\kern0pt}num{\isachardot}{\kern0pt}simps%
\isanewline%
}%
\SNIP{Hybrids-Paper-Statements:thm:gtm-num-1}{%
\isa{\isaconst{gtm{\isacharunderscore}{\kern0pt}num}\ {\isadigit{0}}\ {\isacharequal}{\kern0pt}\ \isaconst{gmlZero}\isasep\isanewline%
}%
\SNIP{Hybrids-Paper-Statements:thm:gtm-num-2}{%
\isaconst{gtm{\isacharunderscore}{\kern0pt}num}\ {\isacharparenleft}{\kern0pt}\isaconst{Suc}\ \isavar{k}{\isacharparenright}{\kern0pt}\ {\isacharequal}{\kern0pt}\ \isaconst{gmlSuc}\ {\isacharparenleft}{\kern0pt}\isaconst{gtm{\isacharunderscore}{\kern0pt}num}\ \isavar{k}{\isacharparenright}{\kern0pt}}%
}%
\SNIP{Hybrids-Paper-Statements:thm:gtm-sholds-0}{%
\isakeywordONE{thm}\isamarkupfalse%
\ gtm{\isacharunderscore}{\kern0pt}sholds{\isachardot}{\kern0pt}simps%
\isanewline%
}%
\SNIP{Hybrids-Paper-Statements:thm:gtm-sholds-1}{%
\isa{\isaconst{gtm{\isacharunderscore}{\kern0pt}sholds}\ {\isacharparenleft}{\kern0pt}\isaconst{gmsJOk}\ \isavar{{\isasymGamma}}{\isacharparenright}{\kern0pt}\ {\isacharequal}{\kern0pt}\ \isaconst{gtm{\isacharunderscore}{\kern0pt}jC}\ \isavar{{\isasymGamma}}\isasep\isanewline%
}%
\SNIP{Hybrids-Paper-Statements:thm:gtm-sholds-2}{%
\isaconst{gtm{\isacharunderscore}{\kern0pt}sholds}\ {\isacharparenleft}{\kern0pt}\isaconst{gmsJTy}\ \isavar{{\isasymGamma}}\ \isavar{A}{\isacharparenright}{\kern0pt}\ {\isacharequal}{\kern0pt}\ \isaconst{gtm{\isacharunderscore}{\kern0pt}jT}\ \isavar{{\isasymGamma}}\ \isavar{A}\isasep\isanewline%
}%
\SNIP{Hybrids-Paper-Statements:thm:gtm-sholds-3}{%
\isaconst{gtm{\isacharunderscore}{\kern0pt}sholds}\ {\isacharparenleft}{\kern0pt}\isaconst{gmsJTyEq}\ \isavar{{\isasymGamma}}\ \isavar{A}\ \isavar{B}{\isacharparenright}{\kern0pt}\ {\isacharequal}{\kern0pt}\ \isaconst{gtm{\isacharunderscore}{\kern0pt}jTE}\ \isavar{{\isasymGamma}}\ \isavar{A}\ \isavar{B}\isasep\isanewline%
}%
\SNIP{Hybrids-Paper-Statements:thm:gtm-sholds-4}{%
\isaconst{gtm{\isacharunderscore}{\kern0pt}sholds}\ {\isacharparenleft}{\kern0pt}\isaconst{gmsJEl}\ \isavar{{\isasymGamma}}\ \isavar{a}\ \isavar{A}{\isacharparenright}{\kern0pt}\ {\isacharequal}{\kern0pt}\ \isaconst{gtm{\isacharunderscore}{\kern0pt}jE}\ \isavar{{\isasymGamma}}\ \isavar{a}\ \isavar{A}\isasep\isanewline%
}%
\SNIP{Hybrids-Paper-Statements:thm:gtm-sholds-5}{%
\isaconst{gtm{\isacharunderscore}{\kern0pt}sholds}\ {\isacharparenleft}{\kern0pt}\isaconst{gmsJElEq}\ \isavar{{\isasymGamma}}\ \isavar{a}\ \isavar{b}\ \isavar{A}{\isacharparenright}{\kern0pt}\ {\isacharequal}{\kern0pt}\ \isaconst{gtm{\isacharunderscore}{\kern0pt}jEE}\ \isavar{{\isasymGamma}}\ \isavar{a}\ \isavar{b}\ \isavar{A}}%
}%
\SNIP{Hybrids-Paper-Statements:thm:gtm-no-0eqS-0}{%
\isakeywordONE{thm}\isamarkupfalse%
\ gtm{\isacharunderscore}{\kern0pt}no{\isacharunderscore}{\kern0pt}{\isadigit{0}}eqS%
\isanewline%
}%
\SNIP{Hybrids-Paper-Statements:thm:gtm-no-0eqS-1}{%
\isa{{\isasymnot}\ \isaconst{gml{\isacharunderscore}{\kern0pt}derF}\ \isavar{n}\ {\isacharparenleft}{\kern0pt}\isaconst{JElEq}\ {\isacharbrackleft}{\kern0pt}{\isacharbrackright}{\kern0pt}\ \isaconst{gmlZero}\ {\isacharparenleft}{\kern0pt}\isaconst{gmlSuc}\ \isaconst{gmlZero}{\isacharparenright}{\kern0pt}\ \isaconst{gmlNat}{\isacharparenright}{\kern0pt}}%
}%
\SNIP{Hybrids-Paper-Statements:thm:gtm-no-id01-0}{%
\isakeywordONE{thm}\isamarkupfalse%
\ gtm{\isacharunderscore}{\kern0pt}no{\isacharunderscore}{\kern0pt}id{\isadigit{0}}{\isadigit{1}}%
\isanewline%
}%
\SNIP{Hybrids-Paper-Statements:thm:gtm-no-id01-1}{%
\isa{{\isasymnot}\ \isaconst{gml{\isacharunderscore}{\kern0pt}derF}\ \isavar{n}\ {\isacharparenleft}{\kern0pt}\isaconst{JEl}\ {\isacharbrackleft}{\kern0pt}{\isacharbrackright}{\kern0pt}\ \isavar{p}\ {\isacharparenleft}{\kern0pt}\isaconst{gmlId}\ \isaconst{gmlNat}\ \isaconst{gmlZero}\ {\isacharparenleft}{\kern0pt}\isaconst{gmlSuc}\ \isaconst{gmlZero}{\isacharparenright}{\kern0pt}{\isacharparenright}{\kern0pt}{\isacharparenright}{\kern0pt}}%
}%
\SNIP{Hybrids-Paper-Statements:thm:gtm-no-Fin0-0}{%
\isakeywordONE{thm}\isamarkupfalse%
\ gtm{\isacharunderscore}{\kern0pt}no{\isacharunderscore}{\kern0pt}Fin{\isadigit{0}}%
\isanewline%
}%
\SNIP{Hybrids-Paper-Statements:thm:gtm-no-Fin0-1}{%
\isa{{\isasymnot}\ \isaconst{gml{\isacharunderscore}{\kern0pt}derF}\ \isavar{n}\ {\isacharparenleft}{\kern0pt}\isaconst{JEl}\ {\isacharbrackleft}{\kern0pt}{\isacharbrackright}{\kern0pt}\ \isavar{c}\ {\isacharparenleft}{\kern0pt}\isaconst{gmlFin}\ {\isadigit{0}}{\isacharparenright}{\kern0pt}{\isacharparenright}{\kern0pt}}%
}%
\SNIP{Hybrids-Paper-Statements:thm:gtm-eval-0}{%
\isakeywordONE{thm}\isamarkupfalse%
\ gtm{\isacharunderscore}{\kern0pt}eval%
\isanewline%
}%
\SNIP{Hybrids-Paper-Statements:thm:gtm-eval-1}{%
\isa{\isaconst{gml{\isacharunderscore}{\kern0pt}derF}\ \isavar{n}\ {\isacharparenleft}{\kern0pt}\isaconst{JEl}\ {\isacharbrackleft}{\kern0pt}{\isacharbrackright}{\kern0pt}\ \isavar{a}\ \isaconst{gmlNat}{\isacharparenright}{\kern0pt}\ {\isasymLongrightarrow}\ {\isasymexists}\isabound{k}{\isachardot}{\kern0pt}\ \isaconst{gtm{\isacharunderscore}{\kern0pt}gnv}\ \isavar{a}\ \isabound{k}}%
}%
\SNIP{Hybrids-Paper-Statements:thm:gtm-eval-unique-0}{%
\isakeywordONE{thm}\isamarkupfalse%
\ gtm{\isacharunderscore}{\kern0pt}eval{\isacharunderscore}{\kern0pt}unique%
\isanewline%
}%
\SNIP{Hybrids-Paper-Statements:thm:gtm-eval-unique-1}{%
\isa{\isaconst{gml{\isacharunderscore}{\kern0pt}derF}\ \isavar{n}\ {\isacharparenleft}{\kern0pt}\isaconst{JEl}\ {\isacharbrackleft}{\kern0pt}{\isacharbrackright}{\kern0pt}\ \isavar{a}\ \isaconst{gmlNat}{\isacharparenright}{\kern0pt}\ {\isasymLongrightarrow}\ {\isasymexists}{\isacharbang}{\kern0pt}\isabound{k}{\isachardot}{\kern0pt}\ \isaconst{gtm{\isacharunderscore}{\kern0pt}gnv}\ \isavar{a}\ \isabound{k}}%
}%
\SNIP{Hybrids-Paper-Statements:thm:gtm-eval-red-0}{%
\isakeywordONE{thm}\isamarkupfalse%
\ gtm{\isacharunderscore}{\kern0pt}eval{\isacharunderscore}{\kern0pt}red%
\isanewline%
}%
\SNIP{Hybrids-Paper-Statements:thm:gtm-eval-red-1}{%
\isa{\isaconst{gml{\isacharunderscore}{\kern0pt}derF}\ \isavar{n}\ {\isacharparenleft}{\kern0pt}\isaconst{JEl}\ {\isacharbrackleft}{\kern0pt}{\isacharbrackright}{\kern0pt}\ \isavar{a}\ \isaconst{gmlNat}{\isacharparenright}{\kern0pt}\ {\isasymLongrightarrow}\ {\isasymexists}\isabound{k}{\isachardot}{\kern0pt}\ \isaconst{gtm{\isacharunderscore}{\kern0pt}gstS}\isactrlsup {\isacharasterisk}{\kern0pt}\isactrlsup {\isacharasterisk}{\kern0pt}\ \isavar{a}\ {\isacharparenleft}{\kern0pt}\isaconst{gtm{\isacharunderscore}{\kern0pt}num}\ \isabound{k}{\isacharparenright}{\kern0pt}}%
}%
\SNIP{Hybrids-Paper-Statements:thm:gtm-eval-eq-0}{%
\isakeywordONE{thm}\isamarkupfalse%
\ gtm{\isacharunderscore}{\kern0pt}eval{\isacharunderscore}{\kern0pt}eq%
\isanewline%
}%
\SNIP{Hybrids-Paper-Statements:thm:gtm-eval-eq-1}{%
\isa{\isaconst{gml{\isacharunderscore}{\kern0pt}derF}\ \isavar{n}\ {\isacharparenleft}{\kern0pt}\isaconst{JElEq}\ {\isacharbrackleft}{\kern0pt}{\isacharbrackright}{\kern0pt}\ \isavar{a}\ \isavar{b}\ \isaconst{gmlNat}{\isacharparenright}{\kern0pt}\ {\isasymLongrightarrow}\ {\isasymexists}\isabound{k}{\isachardot}{\kern0pt}\ \isaconst{gtm{\isacharunderscore}{\kern0pt}gnv}\ \isavar{a}\ \isabound{k}\ {\isasymand}\ \isaconst{gtm{\isacharunderscore}{\kern0pt}gnv}\ \isavar{b}\ \isabound{k}}%
}%
\SNIP{Hybrids-Paper-Statements:thm:gtm-num-inj-0}{%
\isakeywordONE{thm}\isamarkupfalse%
\ gtm{\isacharunderscore}{\kern0pt}num{\isacharunderscore}{\kern0pt}inj%
\isanewline%
}%
\SNIP{Hybrids-Paper-Statements:thm:gtm-num-inj-1}{%
\isa{\isaconst{gml{\isacharunderscore}{\kern0pt}derF}\ \isavar{n}\ {\isacharparenleft}{\kern0pt}\isaconst{JElEq}\ {\isacharbrackleft}{\kern0pt}{\isacharbrackright}{\kern0pt}\ {\isacharparenleft}{\kern0pt}\isaconst{gtm{\isacharunderscore}{\kern0pt}num}\ \isavar{j}{\isacharparenright}{\kern0pt}\ {\isacharparenleft}{\kern0pt}\isaconst{gtm{\isacharunderscore}{\kern0pt}num}\ \isavar{k}{\isacharparenright}{\kern0pt}\ \isaconst{gmlNat}{\isacharparenright}{\kern0pt}\ {\isasymLongrightarrow}\ \isavar{j}\ {\isacharequal}{\kern0pt}\ \isavar{k}}%
}%
\SNIP{Hybrids-Paper-Statements:thm:gtm-strict-sound-0}{%
\isakeywordONE{thm}\isamarkupfalse%
\ gtm{\isacharunderscore}{\kern0pt}strict{\isacharunderscore}{\kern0pt}sound%
\isanewline%
}%
\SNIP{Hybrids-Paper-Statements:thm:gtm-strict-sound-1}{%
\isa{\isaconst{gms{\isacharunderscore}{\kern0pt}sder{\isacharunderscore}{\kern0pt}noU}\ \isavar{J}\ {\isasymLongrightarrow}\ \isaconst{gtm{\isacharunderscore}{\kern0pt}sholds}\ \isavar{J}}%
}%
\SNIP{Hybrids-Paper-Statements:thm:gtm-strict-no-0eqS-0}{%
\isakeywordONE{thm}\isamarkupfalse%
\ gtm{\isacharunderscore}{\kern0pt}strict{\isacharunderscore}{\kern0pt}no{\isacharunderscore}{\kern0pt}{\isadigit{0}}eqS%
\isanewline%
}%
\SNIP{Hybrids-Paper-Statements:thm:gtm-strict-no-0eqS-1}{%
\isa{{\isasymnot}\ \isaconst{gms{\isacharunderscore}{\kern0pt}jElEq}\ \isaconst{False}\ {\isacharbrackleft}{\kern0pt}{\isacharbrackright}{\kern0pt}\ \isaconst{gmsZero}\ {\isacharparenleft}{\kern0pt}\isaconst{gmsSuc}\ \isaconst{gmsZero}{\isacharparenright}{\kern0pt}\ \isaconst{gmsNat}}%
}%
\SNIP{Hybrids-Paper-Statements:thm:gtm-strict-no-id01-0}{%
\isakeywordONE{thm}\isamarkupfalse%
\ gtm{\isacharunderscore}{\kern0pt}strict{\isacharunderscore}{\kern0pt}no{\isacharunderscore}{\kern0pt}id{\isadigit{0}}{\isadigit{1}}%
\isanewline%
}%
\SNIP{Hybrids-Paper-Statements:thm:gtm-strict-no-id01-1}{%
\isa{{\isasymnot}\ \isaconst{gms{\isacharunderscore}{\kern0pt}jEl}\ \isaconst{False}\ {\isacharbrackleft}{\kern0pt}{\isacharbrackright}{\kern0pt}\ \isavar{p}\ {\isacharparenleft}{\kern0pt}\isaconst{gmsId}\ \isaconst{gmsNat}\ \isaconst{gmsZero}\ {\isacharparenleft}{\kern0pt}\isaconst{gmsSuc}\ \isaconst{gmsZero}{\isacharparenright}{\kern0pt}{\isacharparenright}{\kern0pt}}%
}%
\SNIP{Hybrids-Paper-Statements:thm:gtm-strict-eval-unique-0}{%
\isakeywordONE{thm}\isamarkupfalse%
\ gtm{\isacharunderscore}{\kern0pt}strict{\isacharunderscore}{\kern0pt}eval{\isacharunderscore}{\kern0pt}unique%
\isanewline%
}%
\SNIP{Hybrids-Paper-Statements:thm:gtm-strict-eval-unique-1}{%
\isa{\isaconst{gms{\isacharunderscore}{\kern0pt}jEl}\ \isaconst{False}\ {\isacharbrackleft}{\kern0pt}{\isacharbrackright}{\kern0pt}\ \isavar{a}\ \isaconst{gmsNat}\ {\isasymLongrightarrow}\ {\isasymexists}{\isacharbang}{\kern0pt}\isabound{k}{\isachardot}{\kern0pt}\ \isaconst{gtm{\isacharunderscore}{\kern0pt}nv}\ \isavar{a}\ \isabound{k}}%
}%
\SNIP{Hybrids-Paper-Statements:thm:gtm-strict-eval-eq-0}{%
\isakeywordONE{thm}\isamarkupfalse%
\ gtm{\isacharunderscore}{\kern0pt}strict{\isacharunderscore}{\kern0pt}eval{\isacharunderscore}{\kern0pt}eq%
\isanewline%
}%
\SNIP{Hybrids-Paper-Statements:thm:gtm-strict-eval-eq-1}{%
\isa{\isaconst{gms{\isacharunderscore}{\kern0pt}jElEq}\ \isaconst{False}\ {\isacharbrackleft}{\kern0pt}{\isacharbrackright}{\kern0pt}\ \isavar{a}\ \isavar{b}\ \isaconst{gmsNat}\ {\isasymLongrightarrow}\ {\isasymexists}\isabound{k}{\isachardot}{\kern0pt}\ \isaconst{gtm{\isacharunderscore}{\kern0pt}nv}\ \isavar{a}\ \isabound{k}\ {\isasymand}\ \isaconst{gtm{\isacharunderscore}{\kern0pt}nv}\ \isavar{b}\ \isabound{k}}%
}%
\SNIP{Hybrids-Paper-Statements:thm:gtm-strict-num-inj-0}{%
\isakeywordONE{thm}\isamarkupfalse%
\ gtm{\isacharunderscore}{\kern0pt}strict{\isacharunderscore}{\kern0pt}num{\isacharunderscore}{\kern0pt}inj%
\isanewline%
}%
\SNIP{Hybrids-Paper-Statements:thm:gtm-strict-num-inj-1}{%
\isa{\isaconst{gms{\isacharunderscore}{\kern0pt}jElEq}\ \isaconst{False}\ {\isacharbrackleft}{\kern0pt}{\isacharbrackright}{\kern0pt}\ {\isacharparenleft}{\kern0pt}\isaconst{gtm{\isacharunderscore}{\kern0pt}snum}\ \isavar{j}{\isacharparenright}{\kern0pt}\ {\isacharparenleft}{\kern0pt}\isaconst{gtm{\isacharunderscore}{\kern0pt}snum}\ \isavar{k}{\isacharparenright}{\kern0pt}\ \isaconst{gmsNat}\ {\isasymLongrightarrow}\ \isavar{j}\ {\isacharequal}{\kern0pt}\ \isavar{k}}%
}%
\SNIP{Hybrids-Paper-Statements:thm:gtm-church-no-0eqS-0}{%
\isakeywordONE{thm}\isamarkupfalse%
\ gtm{\isacharunderscore}{\kern0pt}church{\isacharunderscore}{\kern0pt}no{\isacharunderscore}{\kern0pt}{\isadigit{0}}eqS%
\isanewline%
}%
\SNIP{Hybrids-Paper-Statements:thm:gtm-church-no-0eqS-1}{%
\isa{{\isasymnot}\ \isaconst{gmsa{\isacharunderscore}{\kern0pt}jElEq}\ \isaconst{False}\ {\isacharbrackleft}{\kern0pt}{\isacharbrackright}{\kern0pt}\ \isaconst{gmsaZero}\ {\isacharparenleft}{\kern0pt}\isaconst{gmsaSuc}\ \isaconst{gmsaZero}{\isacharparenright}{\kern0pt}\ \isaconst{gmsaNat}}%
}%
\SNIP{Hybrids-Paper-Statements:thm:gtm-church-eval-0}{%
\isakeywordONE{thm}\isamarkupfalse%
\ gtm{\isacharunderscore}{\kern0pt}church{\isacharunderscore}{\kern0pt}eval%
\isanewline%
}%
\SNIP{Hybrids-Paper-Statements:thm:gtm-church-eval-1}{%
\isa{\isaconst{gmsa{\isacharunderscore}{\kern0pt}jEl}\ \isaconst{False}\ {\isacharbrackleft}{\kern0pt}{\isacharbrackright}{\kern0pt}\ \isavar{a}\ \isaconst{gmsaNat}\ {\isasymLongrightarrow}\ {\isasymexists}{\isacharbang}{\kern0pt}\isabound{k}{\isachardot}{\kern0pt}\ \isaconst{gtm{\isacharunderscore}{\kern0pt}nv}\ {\isacharparenleft}{\kern0pt}\isaconst{gmsa{\isacharunderscore}{\kern0pt}erO}\ \isavar{a}{\isacharparenright}{\kern0pt}\ \isabound{k}}%
}%
\SNIP{Hybrids-Paper-Statements:thm:gtg-chain-def-0}{%
\isakeywordONE{thm}\isamarkupfalse%
\ gtg{\isacharunderscore}{\kern0pt}chain{\isacharunderscore}{\kern0pt}def%
\isanewline%
}%
\SNIP{Hybrids-Paper-Statements:thm:gtg-chain-def-1}{%
\isa{\isaconst{gtg{\isacharunderscore}{\kern0pt}chain}\ \isavar{mem}\ \isavar{n}\ {\isasymequiv}\ {\isasymexists}\isabound{U}{\isachardot}{\kern0pt}\ {\isacharparenleft}{\kern0pt}{\isasymforall}\isabound{i}{\isacharless}{\kern0pt}\isavar{n}{\isachardot}{\kern0pt}\ \isaconst{gzf{\isacharunderscore}{\kern0pt}frm{\isachardot}{\kern0pt}gml{\isacharunderscore}{\kern0pt}psat}\ \isavar{mem}\ {\isacharparenleft}{\kern0pt}{\isasymlambda}{\isacharunderscore}{\kern0pt}{\isachardot}{\kern0pt}\ \isabound{U}\ \isabound{i}{\isacharparenright}{\kern0pt}\ \isaconst{rga{\isachardot}{\kern0pt}gml{\isacharunderscore}{\kern0pt}uZ}\ \isaconst{True}{\isacharparenright}{\kern0pt}\ {\isasymand}\ {\isacharparenleft}{\kern0pt}{\isasymforall}\isabound{i}{\isachardot}{\kern0pt}\ \isaconst{Suc}\ \isabound{i}\ {\isacharless}{\kern0pt}\ \isavar{n}\ {\isasymlongrightarrow}\ \isavar{mem}\ {\isacharparenleft}{\kern0pt}\isabound{U}\ \isabound{i}{\isacharparenright}{\kern0pt}\ {\isacharparenleft}{\kern0pt}\isabound{U}\ {\isacharparenleft}{\kern0pt}\isaconst{Suc}\ \isabound{i}{\isacharparenright}{\kern0pt}{\isacharparenright}{\kern0pt}{\isacharparenright}{\kern0pt}}%
}%
\SNIP{Hybrids-Paper-Statements:thm:gmt-d-cU-0}{%
\isakeywordONE{thm}\isamarkupfalse%
\ gmt{\isacharunderscore}{\kern0pt}d{\isacharunderscore}{\kern0pt}cU%
\isanewline%
}%
\SNIP{Hybrids-Paper-Statements:thm:gmt-d-cU-1}{%
\isa{{\isasymlbrakk}\isavar{l{\isacharprime}{\kern0pt}}\ {\isacharless}{\kern0pt}\ \isavar{l}{\isacharsemicolon}{\kern0pt}\ \isaconst{enat}\ \isavar{l}\ {\isacharless}{\kern0pt}\ \isavar{nb}{\isasymrbrakk}\ {\isasymLongrightarrow}\ \isaconst{gmt{\isacharunderscore}{\kern0pt}derF}\ \isavar{nb}\ \isavar{F}\ {\isacharparenleft}{\kern0pt}\isaconst{gmtJEl}\ \isavar{{\isasymGamma}}\ {\isacharparenleft}{\kern0pt}\isaconst{gmtCU}\ \isavar{l{\isacharprime}{\kern0pt}}{\isacharparenright}{\kern0pt}\ {\isacharparenleft}{\kern0pt}\isaconst{gmtU}\ \isavar{l}{\isacharparenright}{\kern0pt}{\isacharparenright}{\kern0pt}}%
}%
\SNIP{Hybrids-Paper-Statements:thm:gmt-d-cUT-0}{%
\isakeywordONE{thm}\isamarkupfalse%
\ gmt{\isacharunderscore}{\kern0pt}d{\isacharunderscore}{\kern0pt}cUT%
\isanewline%
}%
\SNIP{Hybrids-Paper-Statements:thm:gmt-d-cUT-1}{%
\isa{{\isasymlbrakk}\isavar{l{\isacharprime}{\kern0pt}}\ {\isacharless}{\kern0pt}\ \isavar{l}{\isacharsemicolon}{\kern0pt}\ \isaconst{enat}\ \isavar{l}\ {\isacharless}{\kern0pt}\ \isavar{nb}{\isasymrbrakk}\ {\isasymLongrightarrow}\ \isaconst{gmt{\isacharunderscore}{\kern0pt}derF}\ \isavar{nb}\ \isavar{F}\ {\isacharparenleft}{\kern0pt}\isaconst{gmtJTyEq}\ \isavar{{\isasymGamma}}\ {\isacharparenleft}{\kern0pt}\isaconst{gmtT}\ \isavar{l}\ {\isacharparenleft}{\kern0pt}\isaconst{gmtCU}\ \isavar{l{\isacharprime}{\kern0pt}}{\isacharparenright}{\kern0pt}{\isacharparenright}{\kern0pt}\ {\isacharparenleft}{\kern0pt}\isaconst{gmtU}\ \isavar{l{\isacharprime}{\kern0pt}}{\isacharparenright}{\kern0pt}{\isacharparenright}{\kern0pt}}%
}%
\SNIP{Hybrids-Paper-Statements:thm:gmt-d-cum-0}{%
\isakeywordONE{thm}\isamarkupfalse%
\ gmt{\isacharunderscore}{\kern0pt}d{\isacharunderscore}{\kern0pt}cum%
\isanewline%
}%
\SNIP{Hybrids-Paper-Statements:thm:gmt-d-cum-1}{%
\isa{{\isasymlbrakk}\isaconst{gmt{\isacharunderscore}{\kern0pt}derF}\ \isavar{nb}\ \isavar{F}\ {\isacharparenleft}{\kern0pt}\isaconst{gmtJEl}\ \isavar{{\isasymGamma}}\ \isavar{a}\ {\isacharparenleft}{\kern0pt}\isaconst{gmtU}\ \isavar{l{\isacharprime}{\kern0pt}}{\isacharparenright}{\kern0pt}{\isacharparenright}{\kern0pt}{\isacharsemicolon}{\kern0pt}\ \isavar{l{\isacharprime}{\kern0pt}}\ {\isasymle}\ \isavar{l}{\isacharsemicolon}{\kern0pt}\ \isaconst{enat}\ \isavar{l}\ {\isacharless}{\kern0pt}\ \isavar{nb}{\isasymrbrakk}\ {\isasymLongrightarrow}\ \isaconst{gmt{\isacharunderscore}{\kern0pt}derF}\ \isavar{nb}\ \isavar{F}\ {\isacharparenleft}{\kern0pt}\isaconst{gmtJEl}\ \isavar{{\isasymGamma}}\ \isavar{a}\ {\isacharparenleft}{\kern0pt}\isaconst{gmtU}\ \isavar{l}{\isacharparenright}{\kern0pt}{\isacharparenright}{\kern0pt}}%
}%
\SNIP{Hybrids-Paper-Statements:thm:gmt-d-cumT-0}{%
\isakeywordONE{thm}\isamarkupfalse%
\ gmt{\isacharunderscore}{\kern0pt}d{\isacharunderscore}{\kern0pt}cumT%
\isanewline%
}%
\SNIP{Hybrids-Paper-Statements:thm:gmt-d-cumT-1}{%
\isa{{\isasymlbrakk}\isaconst{gmt{\isacharunderscore}{\kern0pt}derF}\ \isavar{nb}\ \isavar{F}\ {\isacharparenleft}{\kern0pt}\isaconst{gmtJEl}\ \isavar{{\isasymGamma}}\ \isavar{a}\ {\isacharparenleft}{\kern0pt}\isaconst{gmtU}\ \isavar{l{\isacharprime}{\kern0pt}}{\isacharparenright}{\kern0pt}{\isacharparenright}{\kern0pt}{\isacharsemicolon}{\kern0pt}\ \isavar{l{\isacharprime}{\kern0pt}}\ {\isasymle}\ \isavar{l}{\isacharsemicolon}{\kern0pt}\ \isaconst{enat}\ \isavar{l}\ {\isacharless}{\kern0pt}\ \isavar{nb}{\isasymrbrakk}\ {\isasymLongrightarrow}\ \isaconst{gmt{\isacharunderscore}{\kern0pt}derF}\ \isavar{nb}\ \isavar{F}\ {\isacharparenleft}{\kern0pt}\isaconst{gmtJTyEq}\ \isavar{{\isasymGamma}}\ {\isacharparenleft}{\kern0pt}\isaconst{gmtT}\ \isavar{l}\ \isavar{a}{\isacharparenright}{\kern0pt}\ {\isacharparenleft}{\kern0pt}\isaconst{gmtT}\ \isavar{l{\isacharprime}{\kern0pt}}\ \isavar{a}{\isacharparenright}{\kern0pt}{\isacharparenright}{\kern0pt}}%
}%
\SNIP{Hybrids-Paper-Statements:thm:gmt-d-cumEq-0}{%
\isakeywordONE{thm}\isamarkupfalse%
\ gmt{\isacharunderscore}{\kern0pt}d{\isacharunderscore}{\kern0pt}cumEq%
\isanewline%
}%
\SNIP{Hybrids-Paper-Statements:thm:gmt-d-cumEq-1}{%
\isa{{\isasymlbrakk}\isaconst{gmt{\isacharunderscore}{\kern0pt}derF}\ \isavar{nb}\ \isavar{F}\ {\isacharparenleft}{\kern0pt}\isaconst{gmtJElEq}\ \isavar{{\isasymGamma}}\ \isavar{a}\ \isavar{b}\ {\isacharparenleft}{\kern0pt}\isaconst{gmtU}\ \isavar{l{\isacharprime}{\kern0pt}}{\isacharparenright}{\kern0pt}{\isacharparenright}{\kern0pt}{\isacharsemicolon}{\kern0pt}\ \isavar{l{\isacharprime}{\kern0pt}}\ {\isasymle}\ \isavar{l}{\isacharsemicolon}{\kern0pt}\ \isaconst{enat}\ \isavar{l}\ {\isacharless}{\kern0pt}\ \isavar{nb}{\isasymrbrakk}\ {\isasymLongrightarrow}\ \isaconst{gmt{\isacharunderscore}{\kern0pt}derF}\ \isavar{nb}\ \isavar{F}\ {\isacharparenleft}{\kern0pt}\isaconst{gmtJElEq}\ \isavar{{\isasymGamma}}\ \isavar{a}\ \isavar{b}\ {\isacharparenleft}{\kern0pt}\isaconst{gmtU}\ \isavar{l}{\isacharparenright}{\kern0pt}{\isacharparenright}{\kern0pt}}%
}%
\SNIP{Hybrids-Paper-Statements:thm:gmt-derF-mono-0}{%
\isakeywordONE{thm}\isamarkupfalse%
\ gmt{\isacharunderscore}{\kern0pt}derF{\isacharunderscore}{\kern0pt}mono%
\isanewline%
}%
\SNIP{Hybrids-Paper-Statements:thm:gmt-derF-mono-1}{%
\isa{{\isasymlbrakk}\isaconst{gmt{\isacharunderscore}{\kern0pt}derF}\ \isavar{n}\ \isavar{F}\ \isavar{J}{\isacharsemicolon}{\kern0pt}\ \isavar{n}\ {\isasymle}\ \isavar{m}{\isasymrbrakk}\ {\isasymLongrightarrow}\ \isaconst{gmt{\isacharunderscore}{\kern0pt}derF}\ \isavar{m}\ \isavar{F}\ \isavar{J}}%
}%
\SNIP{Hybrids-Paper-Statements:thm:gmt-derF-inf-iff-0}{%
\isakeywordONE{thm}\isamarkupfalse%
\ gmt{\isacharunderscore}{\kern0pt}derF{\isacharunderscore}{\kern0pt}inf{\isacharunderscore}{\kern0pt}iff%
\isanewline%
}%
\SNIP{Hybrids-Paper-Statements:thm:gmt-derF-inf-iff-1}{%
\isa{\isaconst{gmt{\isacharunderscore}{\kern0pt}derF}\ {\isasyminfinity}\ \isavar{F}\ \isavar{J}\ {\isacharequal}{\kern0pt}\ {\isacharparenleft}{\kern0pt}{\isasymexists}\isabound{n}{\isachardot}{\kern0pt}\ \isaconst{gmt{\isacharunderscore}{\kern0pt}derF}\ {\isacharparenleft}{\kern0pt}\isaconst{enat}\ \isabound{n}{\isacharparenright}{\kern0pt}\ \isavar{F}\ \isavar{J}{\isacharparenright}{\kern0pt}}%
}%
\SNIP{Hybrids-Paper-Statements:thm:gmt-of-gmu-0}{%
\isakeywordONE{thm}\isamarkupfalse%
\ gmt{\isacharunderscore}{\kern0pt}of{\isacharunderscore}{\kern0pt}gmu%
\isanewline%
}%
\SNIP{Hybrids-Paper-Statements:thm:gmt-of-gmu-1}{%
\isa{{\isasymlbrakk}\isaconst{gml{\isacharunderscore}{\kern0pt}uderF}\ \isavar{F}\ \isavar{J}{\isacharsemicolon}{\kern0pt}\ {\isadigit{0}}\ {\isacharless}{\kern0pt}\ \isavar{nb}{\isasymrbrakk}\ {\isasymLongrightarrow}\ \isaconst{gmt{\isacharunderscore}{\kern0pt}derF}\ \isavar{nb}\ \isavar{F}\ {\isacharparenleft}{\kern0pt}\isaconst{gmt{\isacharunderscore}{\kern0pt}embJ}\ \isavar{J}{\isacharparenright}{\kern0pt}}%
}%
\SNIP{Hybrids-Paper-Statements:thm:gmt-one-iff-0}{%
\isakeywordONE{thm}\isamarkupfalse%
\ gmt{\isacharunderscore}{\kern0pt}one{\isacharunderscore}{\kern0pt}iff%
\isanewline%
}%
\SNIP{Hybrids-Paper-Statements:thm:gmt-one-iff-1}{%
\isa{\isaconst{gmt{\isacharunderscore}{\kern0pt}derF}\ {\isacharparenleft}{\kern0pt}\isaconst{enat}\ {\isadigit{1}}{\isacharparenright}{\kern0pt}\ \isavar{F}\ {\isacharparenleft}{\kern0pt}\isaconst{gmt{\isacharunderscore}{\kern0pt}embJ}\ \isavar{J}{\isacharparenright}{\kern0pt}\ {\isacharequal}{\kern0pt}\ \isaconst{gml{\isacharunderscore}{\kern0pt}uderF}\ \isavar{F}\ \isavar{J}}%
}%
\SNIP{Hybrids-Paper-Statements:thm:gmt-consistent-N-0}{%
\isakeywordONE{thm}\isamarkupfalse%
\ gmt{\isacharunderscore}{\kern0pt}consistent{\isacharunderscore}{\kern0pt}N%
\isanewline%
}%
\SNIP{Hybrids-Paper-Statements:thm:gmt-consistent-N-1}{%
\isa{\isaconst{gtg{\isacharunderscore}{\kern0pt}modelN}\ \isavar{mem}\ \isavar{memp}\ \isavar{mpair}\ \isavar{muni}\ \isavar{mpow}\ \isavar{mrep}\ \isavar{msep}\ \isavar{momg}\ \isavar{mch}\ \isavar{gzh}\ \isavar{gzv}\ \isavar{n}\ {\isasymLongrightarrow}\ {\isasymnot}\ \isaconst{gmt{\isacharunderscore}{\kern0pt}der}\ {\isacharparenleft}{\kern0pt}\isaconst{enat}\ \isavar{n}{\isacharparenright}{\kern0pt}\ {\isacharparenleft}{\kern0pt}\isaconst{gmtJEl}\ {\isacharbrackleft}{\kern0pt}{\isacharbrackright}{\kern0pt}\ \isavar{c}\ {\isacharparenleft}{\kern0pt}\isaconst{gmtFin}\ {\isadigit{0}}{\isacharparenright}{\kern0pt}{\isacharparenright}{\kern0pt}\isasep\isanewline%
}%
\SNIP{Hybrids-Paper-Statements:thm:gmt-consistent-N-2}{%
\isaconst{gtg{\isacharunderscore}{\kern0pt}modelN}\ \isavar{mem}\ \isavar{memp}\ \isavar{mpair}\ \isavar{muni}\ \isavar{mpow}\ \isavar{mrep}\ \isavar{msep}\ \isavar{momg}\ \isavar{mch}\ \isavar{gzh}\ \isavar{gzv}\ \isavar{n}\ {\isasymLongrightarrow}\ {\isasymnot}\ \isaconst{gmt{\isacharunderscore}{\kern0pt}der}\ {\isacharparenleft}{\kern0pt}\isaconst{enat}\ \isavar{n}{\isacharparenright}{\kern0pt}\ {\isacharparenleft}{\kern0pt}\isaconst{gmtJElEq}\ {\isacharbrackleft}{\kern0pt}{\isacharbrackright}{\kern0pt}\ \isaconst{gmtZero}\ {\isacharparenleft}{\kern0pt}\isaconst{gmtSuc}\ \isaconst{gmtZero}{\isacharparenright}{\kern0pt}\ \isaconst{gmtNat}{\isacharparenright}{\kern0pt}}%
}%
\SNIP{Hybrids-Paper-Statements:thm:gmt-consistent-fin-N-0}{%
\isakeywordONE{thm}\isamarkupfalse%
\ gmt{\isacharunderscore}{\kern0pt}consistent{\isacharunderscore}{\kern0pt}fin{\isacharunderscore}{\kern0pt}N%
\isanewline%
}%
\SNIP{Hybrids-Paper-Statements:thm:gmt-consistent-fin-N-1}{%
\isa{\isaconst{gtg{\isacharunderscore}{\kern0pt}modelN{\isacharunderscore}{\kern0pt}core}\ \isavar{mem}\ \isavar{memp}\ \isavar{mpair}\ \isavar{muni}\ \isavar{mpow}\ \isavar{mrep}\ \isavar{msep}\ \isavar{momg}\ \isavar{mch}\ \isavar{gzh}\ \isavar{gzv}\ \isavar{n}\ {\isasymLongrightarrow}\ {\isasymnot}\ \isaconst{gmt{\isacharunderscore}{\kern0pt}der{\isacharunderscore}{\kern0pt}fin}\ {\isacharparenleft}{\kern0pt}\isaconst{enat}\ \isavar{n}{\isacharparenright}{\kern0pt}\ {\isacharparenleft}{\kern0pt}\isaconst{gmtJEl}\ {\isacharbrackleft}{\kern0pt}{\isacharbrackright}{\kern0pt}\ \isavar{c}\ {\isacharparenleft}{\kern0pt}\isaconst{gmtFin}\ {\isadigit{0}}{\isacharparenright}{\kern0pt}{\isacharparenright}{\kern0pt}}%
}%
\SNIP{Hybrids-Paper-Statements:thm:gmt-chainW-def-0}{%
\isakeywordONE{thm}\isamarkupfalse%
\ gmt{\isacharunderscore}{\kern0pt}chainW{\isacharunderscore}{\kern0pt}def%
\isanewline%
}%
\SNIP{Hybrids-Paper-Statements:thm:gmt-chainW-def-1}{%
\isa{\isaconst{gmt{\isacharunderscore}{\kern0pt}chainW}\ \isavar{mem}\ {\isasymequiv}\ {\isasymexists}\isabound{U}{\isachardot}{\kern0pt}\ {\isacharparenleft}{\kern0pt}{\isasymforall}\isabound{i}{\isachardot}{\kern0pt}\ \isaconst{gzf{\isacharunderscore}{\kern0pt}frm{\isachardot}{\kern0pt}gml{\isacharunderscore}{\kern0pt}psat}\ \isavar{mem}\ {\isacharparenleft}{\kern0pt}{\isasymlambda}{\isacharunderscore}{\kern0pt}{\isachardot}{\kern0pt}\ \isabound{U}\ \isabound{i}{\isacharparenright}{\kern0pt}\ \isaconst{rga{\isachardot}{\kern0pt}gml{\isacharunderscore}{\kern0pt}uZ}\ \isaconst{True}{\isacharparenright}{\kern0pt}\ {\isasymand}\ {\isacharparenleft}{\kern0pt}{\isasymforall}\isabound{i}{\isachardot}{\kern0pt}\ \isavar{mem}\ {\isacharparenleft}{\kern0pt}\isabound{U}\ \isabound{i}{\isacharparenright}{\kern0pt}\ {\isacharparenleft}{\kern0pt}\isabound{U}\ {\isacharparenleft}{\kern0pt}\isaconst{Suc}\ \isabound{i}{\isacharparenright}{\kern0pt}{\isacharparenright}{\kern0pt}{\isacharparenright}{\kern0pt}}%
}%
\SNIP{Hybrids-Paper-Statements:thm:gmt-consistent-all-0}{%
\isakeywordONE{thm}\isamarkupfalse%
\ gmt{\isacharunderscore}{\kern0pt}consistent{\isacharunderscore}{\kern0pt}all%
\isanewline%
}%
\SNIP{Hybrids-Paper-Statements:thm:gmt-consistent-all-1}{%
\isa{{\isacharparenleft}{\kern0pt}{\isasymAnd}\isabound{n}{\isachardot}{\kern0pt}\ \isaconst{gtg{\isacharunderscore}{\kern0pt}modelN}\ \isavar{mem}\ \isavar{memp}\ \isavar{mpair}\ \isavar{muni}\ \isavar{mpow}\ \isavar{mrep}\ \isavar{msep}\ \isavar{momg}\ \isavar{mch}\ \isavar{gzh}\ \isavar{gzv}\ \isabound{n}{\isacharparenright}{\kern0pt}\ {\isasymLongrightarrow}\ {\isasymnot}\ \isaconst{gmt{\isacharunderscore}{\kern0pt}der}\ {\isasyminfinity}\ {\isacharparenleft}{\kern0pt}\isaconst{gmtJEl}\ {\isacharbrackleft}{\kern0pt}{\isacharbrackright}{\kern0pt}\ \isavar{c}\ {\isacharparenleft}{\kern0pt}\isaconst{gmtFin}\ {\isadigit{0}}{\isacharparenright}{\kern0pt}{\isacharparenright}{\kern0pt}\isasep\isanewline%
}%
\SNIP{Hybrids-Paper-Statements:thm:gmt-consistent-all-2}{%
{\isacharparenleft}{\kern0pt}{\isasymAnd}\isabound{n}{\isachardot}{\kern0pt}\ \isaconst{gtg{\isacharunderscore}{\kern0pt}modelN}\ \isavar{mem}\ \isavar{memp}\ \isavar{mpair}\ \isavar{muni}\ \isavar{mpow}\ \isavar{mrep}\ \isavar{msep}\ \isavar{momg}\ \isavar{mch}\ \isavar{gzh}\ \isavar{gzv}\ \isabound{n}{\isacharparenright}{\kern0pt}\ {\isasymLongrightarrow}\ {\isasymnot}\ \isaconst{gmt{\isacharunderscore}{\kern0pt}der}\ {\isasyminfinity}\ {\isacharparenleft}{\kern0pt}\isaconst{gmtJElEq}\ {\isacharbrackleft}{\kern0pt}{\isacharbrackright}{\kern0pt}\ \isaconst{gmtZero}\ {\isacharparenleft}{\kern0pt}\isaconst{gmtSuc}\ \isaconst{gmtZero}{\isacharparenright}{\kern0pt}\ \isaconst{gmtNat}{\isacharparenright}{\kern0pt}}%
}%
\SNIP{Hybrids-Paper-Statements:thm:gmt-consistent-W-0}{%
\isakeywordONE{thm}\isamarkupfalse%
\ gmt{\isacharunderscore}{\kern0pt}consistent{\isacharunderscore}{\kern0pt}W%
\isanewline%
}%
\SNIP{Hybrids-Paper-Statements:thm:gmt-consistent-W-1}{%
\isa{\isaconst{gmt{\isacharunderscore}{\kern0pt}modelW}\ \isavar{mem}\ \isavar{memp}\ \isavar{mpair}\ \isavar{muni}\ \isavar{mpow}\ \isavar{mrep}\ \isavar{msep}\ \isavar{momg}\ \isavar{mch}\ \isavar{gzh}\ \isavar{gzv}\ {\isasymLongrightarrow}\ {\isasymnot}\ \isaconst{gmt{\isacharunderscore}{\kern0pt}der}\ {\isasyminfinity}\ {\isacharparenleft}{\kern0pt}\isaconst{gmtJEl}\ {\isacharbrackleft}{\kern0pt}{\isacharbrackright}{\kern0pt}\ \isavar{c}\ {\isacharparenleft}{\kern0pt}\isaconst{gmtFin}\ {\isadigit{0}}{\isacharparenright}{\kern0pt}{\isacharparenright}{\kern0pt}\isasep\isanewline%
}%
\SNIP{Hybrids-Paper-Statements:thm:gmt-consistent-W-2}{%
\isaconst{gmt{\isacharunderscore}{\kern0pt}modelW}\ \isavar{mem}\ \isavar{memp}\ \isavar{mpair}\ \isavar{muni}\ \isavar{mpow}\ \isavar{mrep}\ \isavar{msep}\ \isavar{momg}\ \isavar{mch}\ \isavar{gzh}\ \isavar{gzv}\ {\isasymLongrightarrow}\ {\isasymnot}\ \isaconst{gmt{\isacharunderscore}{\kern0pt}der}\ {\isasyminfinity}\ {\isacharparenleft}{\kern0pt}\isaconst{gmtJElEq}\ {\isacharbrackleft}{\kern0pt}{\isacharbrackright}{\kern0pt}\ \isaconst{gmtZero}\ {\isacharparenleft}{\kern0pt}\isaconst{gmtSuc}\ \isaconst{gmtZero}{\isacharparenright}{\kern0pt}\ \isaconst{gmtNat}{\isacharparenright}{\kern0pt}}%
}%
\SNIP{Hybrids-Paper-Statements:thm:gmt-consistent-A-0}{%
\isakeywordONE{thm}\isamarkupfalse%
\ gmt{\isacharunderscore}{\kern0pt}consistent{\isacharunderscore}{\kern0pt}A%
\isanewline%
}%
\SNIP{Hybrids-Paper-Statements:thm:gmt-consistent-A-1}{%
\isa{\isaconst{gtg{\isacharunderscore}{\kern0pt}modelA}\ \isavar{mem}\ \isavar{memp}\ \isavar{mpair}\ \isavar{muni}\ \isavar{mpow}\ \isavar{mrep}\ \isavar{msep}\ \isavar{momg}\ \isavar{mch}\ \isavar{gzh}\ \isavar{gzv}\ {\isasymLongrightarrow}\ {\isasymnot}\ \isaconst{gmt{\isacharunderscore}{\kern0pt}der}\ {\isasyminfinity}\ {\isacharparenleft}{\kern0pt}\isaconst{gmtJEl}\ {\isacharbrackleft}{\kern0pt}{\isacharbrackright}{\kern0pt}\ \isavar{c}\ {\isacharparenleft}{\kern0pt}\isaconst{gmtFin}\ {\isadigit{0}}{\isacharparenright}{\kern0pt}{\isacharparenright}{\kern0pt}\isasep\isanewline%
}%
\SNIP{Hybrids-Paper-Statements:thm:gmt-consistent-A-2}{%
\isaconst{gtg{\isacharunderscore}{\kern0pt}modelA}\ \isavar{mem}\ \isavar{memp}\ \isavar{mpair}\ \isavar{muni}\ \isavar{mpow}\ \isavar{mrep}\ \isavar{msep}\ \isavar{momg}\ \isavar{mch}\ \isavar{gzh}\ \isavar{gzv}\ {\isasymLongrightarrow}\ {\isasymnot}\ \isaconst{gmt{\isacharunderscore}{\kern0pt}der}\ {\isasyminfinity}\ {\isacharparenleft}{\kern0pt}\isaconst{gmtJElEq}\ {\isacharbrackleft}{\kern0pt}{\isacharbrackright}{\kern0pt}\ \isaconst{gmtZero}\ {\isacharparenleft}{\kern0pt}\isaconst{gmtSuc}\ \isaconst{gmtZero}{\isacharparenright}{\kern0pt}\ \isaconst{gmtNat}{\isacharparenright}{\kern0pt}}%
}%
\SNIP{Hybrids-Paper-Statements:thm:gmt-u-consistent-0}{%
\isakeywordONE{thm}\isamarkupfalse%
\ gmt{\isacharunderscore}{\kern0pt}u{\isacharunderscore}{\kern0pt}consistent%
\isanewline%
}%
\SNIP{Hybrids-Paper-Statements:thm:gmt-u-consistent-1}{%
\isa{{\isasymlbrakk}\isaconst{gz{\isacharunderscore}{\kern0pt}fpmodel}\ \isavar{mem}\ \isavar{memp}\ \isavar{mpair}\ \isavar{muni}\ \isavar{mpow}\ \isavar{mrep}\ \isavar{msep}\ \isavar{momg}\ \isavar{mch}\ \isavar{gzh}\ \isavar{gzv}{\isacharsemicolon}{\kern0pt}\ \isaconst{gzf{\isacharunderscore}{\kern0pt}frm{\isachardot}{\kern0pt}gml{\isacharunderscore}{\kern0pt}psat}\ \isavar{mem}\ \isavar{{\isasymeta}}\ \isaconst{rga{\isachardot}{\kern0pt}gml{\isacharunderscore}{\kern0pt}uZ}\ \isaconst{True}{\isasymrbrakk}\ {\isasymLongrightarrow}\ {\isasymnot}\ \isaconst{gml{\isacharunderscore}{\kern0pt}uder}\ {\isacharparenleft}{\kern0pt}\isaconst{gmluJEl}\ {\isacharbrackleft}{\kern0pt}{\isacharbrackright}{\kern0pt}\ \isavar{c}\ {\isacharparenleft}{\kern0pt}\isaconst{gmluFin}\ {\isadigit{0}}{\isacharparenright}{\kern0pt}{\isacharparenright}{\kern0pt}\isasep\isanewline%
}%
\SNIP{Hybrids-Paper-Statements:thm:gmt-u-consistent-2}{%
{\isasymlbrakk}\isaconst{gz{\isacharunderscore}{\kern0pt}fpmodel}\ \isavar{mem}\ \isavar{memp}\ \isavar{mpair}\ \isavar{muni}\ \isavar{mpow}\ \isavar{mrep}\ \isavar{msep}\ \isavar{momg}\ \isavar{mch}\ \isavar{gzh}\ \isavar{gzv}{\isacharsemicolon}{\kern0pt}\ \isaconst{gzf{\isacharunderscore}{\kern0pt}frm{\isachardot}{\kern0pt}gml{\isacharunderscore}{\kern0pt}psat}\ \isavar{mem}\ \isavar{{\isasymeta}}\ \isaconst{rga{\isachardot}{\kern0pt}gml{\isacharunderscore}{\kern0pt}uZ}\ \isaconst{True}{\isasymrbrakk}\ {\isasymLongrightarrow}\ {\isasymnot}\ \isaconst{gml{\isacharunderscore}{\kern0pt}uder}\ {\isacharparenleft}{\kern0pt}\isaconst{gmluJElEq}\ {\isacharbrackleft}{\kern0pt}{\isacharbrackright}{\kern0pt}\ \isaconst{gmluZero}\ {\isacharparenleft}{\kern0pt}\isaconst{gmluSuc}\ \isaconst{gmluZero}{\isacharparenright}{\kern0pt}\ \isaconst{gmluNat}{\isacharparenright}{\kern0pt}}%
}%
\SNIP{Hybrids-Paper-Statements:thm:gmt-zero-fin-consistent-0}{%
\isakeywordONE{thm}\isamarkupfalse%
\ gmt{\isacharunderscore}{\kern0pt}zero{\isacharunderscore}{\kern0pt}fin{\isacharunderscore}{\kern0pt}consistent%
\isanewline%
}%
\SNIP{Hybrids-Paper-Statements:thm:gmt-zero-fin-consistent-1}{%
\isa{{\isasymnot}\ \isaconst{gmt{\isacharunderscore}{\kern0pt}der{\isacharunderscore}{\kern0pt}fin}\ {\isacharparenleft}{\kern0pt}\isaconst{enat}\ {\isadigit{0}}{\isacharparenright}{\kern0pt}\ {\isacharparenleft}{\kern0pt}\isaconst{gmtJEl}\ {\isacharbrackleft}{\kern0pt}{\isacharbrackright}{\kern0pt}\ \isavar{c}\ {\isacharparenleft}{\kern0pt}\isaconst{gmtFin}\ {\isadigit{0}}{\isacharparenright}{\kern0pt}{\isacharparenright}{\kern0pt}}%
}%
\SNIP{Hybrids-Paper-Statements:thm:gmt-no-self-N-0}{%
\isakeywordONE{thm}\isamarkupfalse%
\ gmt{\isacharunderscore}{\kern0pt}no{\isacharunderscore}{\kern0pt}self{\isacharunderscore}{\kern0pt}N%
\isanewline%
}%
\SNIP{Hybrids-Paper-Statements:thm:gmt-no-self-N-1}{%
\isa{\isaconst{gtg{\isacharunderscore}{\kern0pt}modelN}\ \isavar{mem}\ \isavar{memp}\ \isavar{mpair}\ \isavar{muni}\ \isavar{mpow}\ \isavar{mrep}\ \isavar{msep}\ \isavar{momg}\ \isavar{mch}\ \isavar{gzh}\ \isavar{gzv}\ \isavar{n}\ {\isasymLongrightarrow}\ {\isasymnot}\ \isaconst{gmt{\isacharunderscore}{\kern0pt}der}\ {\isacharparenleft}{\kern0pt}\isaconst{enat}\ \isavar{n}{\isacharparenright}{\kern0pt}\ {\isacharparenleft}{\kern0pt}\isaconst{gmtJEl}\ {\isacharbrackleft}{\kern0pt}{\isacharbrackright}{\kern0pt}\ {\isacharparenleft}{\kern0pt}\isaconst{gmtCU}\ \isavar{l}{\isacharparenright}{\kern0pt}\ {\isacharparenleft}{\kern0pt}\isaconst{gmtU}\ \isavar{l}{\isacharparenright}{\kern0pt}{\isacharparenright}{\kern0pt}}%
}%
\SNIP{Hybrids-Paper-Statements:thm:gmt-no-self-W-0}{%
\isakeywordONE{thm}\isamarkupfalse%
\ gmt{\isacharunderscore}{\kern0pt}no{\isacharunderscore}{\kern0pt}self{\isacharunderscore}{\kern0pt}W%
\isanewline%
}%
\SNIP{Hybrids-Paper-Statements:thm:gmt-no-self-W-1}{%
\isa{\isaconst{gmt{\isacharunderscore}{\kern0pt}modelW}\ \isavar{mem}\ \isavar{memp}\ \isavar{mpair}\ \isavar{muni}\ \isavar{mpow}\ \isavar{mrep}\ \isavar{msep}\ \isavar{momg}\ \isavar{mch}\ \isavar{gzh}\ \isavar{gzv}\ {\isasymLongrightarrow}\ {\isasymnot}\ \isaconst{gmt{\isacharunderscore}{\kern0pt}der}\ {\isasyminfinity}\ {\isacharparenleft}{\kern0pt}\isaconst{gmtJEl}\ {\isacharbrackleft}{\kern0pt}{\isacharbrackright}{\kern0pt}\ {\isacharparenleft}{\kern0pt}\isaconst{gmtCU}\ \isavar{l}{\isacharparenright}{\kern0pt}\ {\isacharparenleft}{\kern0pt}\isaconst{gmtU}\ \isavar{l}{\isacharparenright}{\kern0pt}{\isacharparenright}{\kern0pt}}%
}%
\SNIP{Hybrids-Paper-Statements:thm:zsx-ax-In-0}{%
\isakeywordONE{thm}\isamarkupfalse%
\ zsx{\isacharunderscore}{\kern0pt}ax{\isacharunderscore}{\kern0pt}In%
\isanewline%
}%
\SNIP{Hybrids-Paper-Statements:thm:zsx-ax-In-1}{%
\isa{{\isasymlbrakk}\isaconst{PSati}\ {\isasymin}\ \isavar{gp}{\isacharsemicolon}{\kern0pt}\ \isaconst{PNind}\ {\isasymin}\ \isavar{gp}{\isasymrbrakk}\ {\isasymLongrightarrow}\ \isaconst{rga{\isachardot}{\kern0pt}gzf{\isacharunderscore}{\kern0pt}ent}\ \isavar{gp}\ {\isasymemptyset}\ {\isacharparenleft}{\kern0pt}\isaconst{kur{\isacharunderscore}{\kern0pt}fo{\isachardot}{\kern0pt}satx{\isacharunderscore}{\kern0pt}axIn}\ \isaconst{rga{\isachardot}{\kern0pt}gzEq}\ \isaconst{rga{\isachardot}{\kern0pt}gzMem}\ \isaconst{rga{\isachardot}{\kern0pt}gzAll}\ \isaconst{rga{\isachardot}{\kern0pt}gzPair}\ \isaconst{rga{\isachardot}{\kern0pt}gzUni}\ \isaconst{rga{\isachardot}{\kern0pt}gzSep}\ \isaconst{rga{\isachardot}{\kern0pt}gzEmp}\ \isaconst{rga{\isachardot}{\kern0pt}gzRep}{\isacharparenright}{\kern0pt}}%
}%
\SNIP{Hybrids-Paper-Statements:thm:zsx-ax-Eq-0}{%
\isakeywordONE{thm}\isamarkupfalse%
\ zsx{\isacharunderscore}{\kern0pt}ax{\isacharunderscore}{\kern0pt}Eq%
\isanewline%
}%
\SNIP{Hybrids-Paper-Statements:thm:zsx-ax-Eq-1}{%
\isa{{\isasymlbrakk}\isaconst{PSati}\ {\isasymin}\ \isavar{gp}{\isacharsemicolon}{\kern0pt}\ \isaconst{PNind}\ {\isasymin}\ \isavar{gp}{\isasymrbrakk}\ {\isasymLongrightarrow}\ \isaconst{rga{\isachardot}{\kern0pt}gzf{\isacharunderscore}{\kern0pt}ent}\ \isavar{gp}\ {\isasymemptyset}\ {\isacharparenleft}{\kern0pt}\isaconst{kur{\isacharunderscore}{\kern0pt}fo{\isachardot}{\kern0pt}satx{\isacharunderscore}{\kern0pt}axEq}\ \isaconst{rga{\isachardot}{\kern0pt}gzEq}\ \isaconst{rga{\isachardot}{\kern0pt}gzMem}\ \isaconst{rga{\isachardot}{\kern0pt}gzAll}\ \isaconst{rga{\isachardot}{\kern0pt}gzPair}\ \isaconst{rga{\isachardot}{\kern0pt}gzUni}\ \isaconst{rga{\isachardot}{\kern0pt}gzSep}\ \isaconst{rga{\isachardot}{\kern0pt}gzEmp}\ \isaconst{rga{\isachardot}{\kern0pt}gzRep}{\isacharparenright}{\kern0pt}}%
}%
\SNIP{Hybrids-Paper-Statements:thm:zsx-ax-Neg-0}{%
\isakeywordONE{thm}\isamarkupfalse%
\ zsx{\isacharunderscore}{\kern0pt}ax{\isacharunderscore}{\kern0pt}Neg%
\isanewline%
}%
\SNIP{Hybrids-Paper-Statements:thm:zsx-ax-Neg-1}{%
\isa{{\isasymlbrakk}\isaconst{PSati}\ {\isasymin}\ \isavar{gp}{\isacharsemicolon}{\kern0pt}\ \isaconst{PNind}\ {\isasymin}\ \isavar{gp}{\isasymrbrakk}\ {\isasymLongrightarrow}\ \isaconst{rga{\isachardot}{\kern0pt}gzf{\isacharunderscore}{\kern0pt}ent}\ \isavar{gp}\ {\isasymemptyset}\ {\isacharparenleft}{\kern0pt}\isaconst{fo{\isacharunderscore}{\kern0pt}struct{\isachardot}{\kern0pt}satx{\isacharunderscore}{\kern0pt}axNeg}\ \isaconst{rga{\isachardot}{\kern0pt}gzAll}\ {\isacharparenleft}{\kern0pt}{\isasymlambda}\isabound{x}\ \isabound{e}{\isachardot}{\kern0pt}\ \isaconst{rga{\isachardot}{\kern0pt}gzPair}\ {\isacharparenleft}{\kern0pt}\isaconst{rga{\isachardot}{\kern0pt}gzPair}\ \isabound{x}\ \isabound{x}{\isacharparenright}{\kern0pt}\ {\isacharparenleft}{\kern0pt}\isaconst{rga{\isachardot}{\kern0pt}gzPair}\ \isabound{x}\ \isabound{e}{\isacharparenright}{\kern0pt}{\isacharparenright}{\kern0pt}\ {\isacharparenleft}{\kern0pt}\isaconst{kur{\isacharunderscore}{\kern0pt}fo{\isachardot}{\kern0pt}zsx{\isacharunderscore}{\kern0pt}At}\ \isaconst{rga{\isachardot}{\kern0pt}gzEq}\ \isaconst{rga{\isachardot}{\kern0pt}gzMem}\ \isaconst{rga{\isachardot}{\kern0pt}gzAll}\ \isaconst{rga{\isachardot}{\kern0pt}gzPair}\ \isaconst{rga{\isachardot}{\kern0pt}gzUni}\ \isaconst{rga{\isachardot}{\kern0pt}gzSep}\ \isaconst{rga{\isachardot}{\kern0pt}gzEmp}\ \isaconst{rga{\isachardot}{\kern0pt}gzRep}{\isacharparenright}{\kern0pt}{\isacharparenright}{\kern0pt}}%
}%
\SNIP{Hybrids-Paper-Statements:thm:zsx-ax-Or-0}{%
\isakeywordONE{thm}\isamarkupfalse%
\ zsx{\isacharunderscore}{\kern0pt}ax{\isacharunderscore}{\kern0pt}Or%
\isanewline%
}%
\SNIP{Hybrids-Paper-Statements:thm:zsx-ax-Or-1}{%
\isa{{\isasymlbrakk}\isaconst{PSati}\ {\isasymin}\ \isavar{gp}{\isacharsemicolon}{\kern0pt}\ \isaconst{PNind}\ {\isasymin}\ \isavar{gp}{\isasymrbrakk}\ {\isasymLongrightarrow}\ \isaconst{rga{\isachardot}{\kern0pt}gzf{\isacharunderscore}{\kern0pt}ent}\ \isavar{gp}\ {\isasymemptyset}\ {\isacharparenleft}{\kern0pt}\isaconst{fo{\isacharunderscore}{\kern0pt}struct{\isachardot}{\kern0pt}satx{\isacharunderscore}{\kern0pt}axOr}\ \isaconst{rga{\isachardot}{\kern0pt}gzAll}\ {\isacharparenleft}{\kern0pt}{\isasymlambda}\isabound{x}\ \isabound{e}{\isachardot}{\kern0pt}\ \isaconst{rga{\isachardot}{\kern0pt}gzPair}\ {\isacharparenleft}{\kern0pt}\isaconst{rga{\isachardot}{\kern0pt}gzPair}\ \isabound{x}\ \isabound{x}{\isacharparenright}{\kern0pt}\ {\isacharparenleft}{\kern0pt}\isaconst{rga{\isachardot}{\kern0pt}gzPair}\ \isabound{x}\ \isabound{e}{\isacharparenright}{\kern0pt}{\isacharparenright}{\kern0pt}\ {\isacharparenleft}{\kern0pt}\isaconst{kur{\isacharunderscore}{\kern0pt}fo{\isachardot}{\kern0pt}zsx{\isacharunderscore}{\kern0pt}At}\ \isaconst{rga{\isachardot}{\kern0pt}gzEq}\ \isaconst{rga{\isachardot}{\kern0pt}gzMem}\ \isaconst{rga{\isachardot}{\kern0pt}gzAll}\ \isaconst{rga{\isachardot}{\kern0pt}gzPair}\ \isaconst{rga{\isachardot}{\kern0pt}gzUni}\ \isaconst{rga{\isachardot}{\kern0pt}gzSep}\ \isaconst{rga{\isachardot}{\kern0pt}gzEmp}\ \isaconst{rga{\isachardot}{\kern0pt}gzRep}{\isacharparenright}{\kern0pt}{\isacharparenright}{\kern0pt}}%
}%
\SNIP{Hybrids-Paper-Statements:thm:zsx-ax-All-0}{%
\isakeywordONE{thm}\isamarkupfalse%
\ zsx{\isacharunderscore}{\kern0pt}ax{\isacharunderscore}{\kern0pt}All%
\isanewline%
}%
\SNIP{Hybrids-Paper-Statements:thm:zsx-ax-All-1}{%
\isa{{\isasymlbrakk}\isaconst{PSati}\ {\isasymin}\ \isavar{gp}{\isacharsemicolon}{\kern0pt}\ \isaconst{PNind}\ {\isasymin}\ \isavar{gp}{\isasymrbrakk}\ {\isasymLongrightarrow}\ \isaconst{rga{\isachardot}{\kern0pt}gzf{\isacharunderscore}{\kern0pt}ent}\ \isavar{gp}\ {\isasymemptyset}\ {\isacharparenleft}{\kern0pt}\isaconst{fo{\isacharunderscore}{\kern0pt}struct{\isachardot}{\kern0pt}satx{\isacharunderscore}{\kern0pt}axAll}\ \isaconst{rga{\isachardot}{\kern0pt}gzAll}\ {\isacharparenleft}{\kern0pt}{\isasymlambda}\isabound{x}\ \isabound{e}{\isachardot}{\kern0pt}\ \isaconst{rga{\isachardot}{\kern0pt}gzPair}\ {\isacharparenleft}{\kern0pt}\isaconst{rga{\isachardot}{\kern0pt}gzPair}\ \isabound{x}\ \isabound{x}{\isacharparenright}{\kern0pt}\ {\isacharparenleft}{\kern0pt}\isaconst{rga{\isachardot}{\kern0pt}gzPair}\ \isabound{x}\ \isabound{e}{\isacharparenright}{\kern0pt}{\isacharparenright}{\kern0pt}\ {\isacharparenleft}{\kern0pt}\isaconst{kur{\isacharunderscore}{\kern0pt}fo{\isachardot}{\kern0pt}zsx{\isacharunderscore}{\kern0pt}At}\ \isaconst{rga{\isachardot}{\kern0pt}gzEq}\ \isaconst{rga{\isachardot}{\kern0pt}gzMem}\ \isaconst{rga{\isachardot}{\kern0pt}gzAll}\ \isaconst{rga{\isachardot}{\kern0pt}gzPair}\ \isaconst{rga{\isachardot}{\kern0pt}gzUni}\ \isaconst{rga{\isachardot}{\kern0pt}gzSep}\ \isaconst{rga{\isachardot}{\kern0pt}gzEmp}\ \isaconst{rga{\isachardot}{\kern0pt}gzRep}{\isacharparenright}{\kern0pt}{\isacharparenright}{\kern0pt}}%
}%
\SNIP{Hybrids-Paper-Statements:thm:zsx-ax-Tarski-0}{%
\isakeywordONE{thm}\isamarkupfalse%
\ zsx{\isacharunderscore}{\kern0pt}ax{\isacharunderscore}{\kern0pt}Tarski%
\isanewline%
}%
\SNIP{Hybrids-Paper-Statements:thm:zsx-ax-Tarski-1}{%
\isa{{\isasymlbrakk}\isaconst{PSati}\ {\isasymin}\ \isavar{gp}{\isacharsemicolon}{\kern0pt}\ \isaconst{PNind}\ {\isasymin}\ \isavar{gp}{\isasymrbrakk}\ {\isasymLongrightarrow}\ \isaconst{rga{\isachardot}{\kern0pt}gzf{\isacharunderscore}{\kern0pt}ent}\ \isavar{gp}\ {\isasymemptyset}\ {\isacharparenleft}{\kern0pt}\isaconst{kur{\isacharunderscore}{\kern0pt}fo{\isachardot}{\kern0pt}satx{\isacharunderscore}{\kern0pt}axTarski}\ \isaconst{rga{\isachardot}{\kern0pt}gzEq}\ \isaconst{rga{\isachardot}{\kern0pt}gzMem}\ \isaconst{rga{\isachardot}{\kern0pt}gzAll}\ \isaconst{rga{\isachardot}{\kern0pt}gzPair}\ \isaconst{rga{\isachardot}{\kern0pt}gzUni}\ \isaconst{rga{\isachardot}{\kern0pt}gzSep}\ \isaconst{rga{\isachardot}{\kern0pt}gzEmp}\ \isaconst{rga{\isachardot}{\kern0pt}gzRep}{\isacharparenright}{\kern0pt}}%
}%
\SNIP{Hybrids-Paper-Statements:context:rga-syntax-0}{%
\isakeywordONE{context}\isamarkupfalse%
\ rga{\isacharunderscore}{\kern0pt}syntax%
}%
\SNIP{Hybrids-Paper-Statements:thm:gzf-ent-mono-0}{%
\isakeywordONE{thm}\isamarkupfalse%
\ gzf{\isacharunderscore}{\kern0pt}ent{\isacharunderscore}{\kern0pt}mono%
\isanewline%
}%
\SNIP{Hybrids-Paper-Statements:thm:gzf-ent-mono-1}{%
\isa{{\isasymlbrakk}\isaconst{gzf{\isacharunderscore}{\kern0pt}le}\ \isavar{gp}\ \isavar{gq}{\isacharsemicolon}{\kern0pt}\ \isaconst{gzf{\isacharunderscore}{\kern0pt}ent}\ \isavar{gp}\ \isavar{{\isasymGamma}}\ \isavar{c}{\isasymrbrakk}\ {\isasymLongrightarrow}\ \isaconst{gzf{\isacharunderscore}{\kern0pt}ent}\ \isavar{gq}\ \isavar{{\isasymGamma}}\ \isavar{c}}%
}%
\SNIP{Hybrids-Paper-Statements:thm:gzf-rga-embed-0}{%
\isakeywordONE{thm}\isamarkupfalse%
\ gzf{\isacharunderscore}{\kern0pt}rga{\isacharunderscore}{\kern0pt}embed%
\isanewline%
}%
\SNIP{Hybrids-Paper-Statements:thm:gzf-rga-embed-1}{%
\isa{\isaconst{prf{\isacharunderscore}{\kern0pt}derives{\isachardot}{\kern0pt}entails}\ \isaconst{rga{\isachardot}{\kern0pt}derives}\ \isavar{H}\ \isavar{c}\ {\isasymLongrightarrow}\ \isaconst{gzf{\isacharunderscore}{\kern0pt}ent}\ \isavar{gp}\ \isavar{H}\ \isavar{c}}%
}%
\SNIP{Hybrids-Paper-Statements:thm:gzf-pure-fm-decided-0}{%
\isakeywordONE{thm}\isamarkupfalse%
\ gzf{\isacharunderscore}{\kern0pt}pure{\isacharunderscore}{\kern0pt}fm{\isacharunderscore}{\kern0pt}decided%
\isanewline%
}%
\SNIP{Hybrids-Paper-Statements:thm:gzf-pure-fm-decided-1}{%
\isa{{\isasymlbrakk}\isaconst{PSati}\ {\isasymin}\ \isavar{gp}{\isacharsemicolon}{\kern0pt}\ \isaconst{gset{\isacharunderscore}{\kern0pt}ops{\isachardot}{\kern0pt}pure{\isacharunderscore}{\kern0pt}fm}\ \isaconst{gzEq}\ \isaconst{gzMem}\ \isaconst{gzAll}\ \isavar{k}\ \isavar{{\isasymphi}}{\isacharsemicolon}{\kern0pt}\ {\isasymAnd}\isabound{i}{\isachardot}{\kern0pt}\ \isabound{i}\ {\isacharless}{\kern0pt}\ \isavar{k}\ {\isasymLongrightarrow}\ \isaconst{gzS}\ {\isacharparenleft}{\kern0pt}\isaconst{trmVar}\ \isabound{i}{\isacharparenright}{\kern0pt}\ {\isacharbar}{\kern0pt}{\isasymin}{\isacharbar}{\kern0pt}\ \isavar{{\isasymGamma}}{\isasymrbrakk}\ {\isasymLongrightarrow}\ \isaconst{gzf{\isacharunderscore}{\kern0pt}ent}\ \isavar{gp}\ \isavar{{\isasymGamma}}\ {\isacharparenleft}{\kern0pt}\isavar{{\isasymphi}}\ \isactrlbold B{\isacharparenright}{\kern0pt}}%
}%
\SNIP{Hybrids-Paper-Statements:thm:gzf-zf-embed-0}{%
\isakeywordONE{thm}\isamarkupfalse%
\ gzf{\isacharunderscore}{\kern0pt}zf{\isacharunderscore}{\kern0pt}embed%
\isanewline%
}%
\SNIP{Hybrids-Paper-Statements:thm:gzf-zf-embed-1}{%
\isa{{\isasymlbrakk}\isaconst{PSati}\ {\isasymin}\ \isavar{gp}{\isacharsemicolon}{\kern0pt}\ \isaconst{PInf}\ {\isasymin}\ \isavar{gp}{\isacharsemicolon}{\kern0pt}\ \isaconst{prf{\isacharunderscore}{\kern0pt}derives{\isachardot}{\kern0pt}valid}\ {\isacharparenleft}{\kern0pt}\isaconst{zf{\isacharunderscore}{\kern0pt}syntax{\isachardot}{\kern0pt}derives}\ {\isasymlbrace}\isaconst{roNot}{\isasymrbrace}\ {\isasymlbrace}\isaconst{roOr}{\isasymrbrace}\ {\isasymlbrace}\isaconst{roEq}{\isasymrbrace}\ {\isadigit{1}}{\isadigit{0}}\ {\isadigit{1}}{\isadigit{1}}\ \isavar{wac}{\isacharparenright}{\kern0pt}\ \isavar{P}{\isacharsemicolon}{\kern0pt}\ \isaconst{zf{\isacharunderscore}{\kern0pt}syntax{\isachardot}{\kern0pt}zz{\isacharunderscore}{\kern0pt}zwf{\isacharunderscore}{\kern0pt}prf}\ {\isasymlbrace}\isaconst{roNot}{\isasymrbrace}\ {\isasymlbrace}\isaconst{roOr}{\isasymrbrace}\ {\isasymlbrace}\isaconst{roEq}{\isasymrbrace}\ {\isadigit{1}}{\isadigit{0}}\ {\isadigit{1}}{\isadigit{1}}\ \isavar{P}{\isacharsemicolon}{\kern0pt}\ \isavar{P}\ {\isasymC}{\isasymlbrakk}\isavar{{\isasymGamma}}\ {\isasymturnstile}\ \isavar{c}{\isasymrbrakk}{\isacharsemicolon}{\kern0pt}\ {\isasymAnd}\isabound{i}{\isachardot}{\kern0pt}\ \isaconst{free}\ \isabound{i}\ \isavar{{\isasymGamma}}\ {\isasymLongrightarrow}\ \isabound{i}\ {\isacharbar}{\kern0pt}{\isasymin}{\isacharbar}{\kern0pt}\ \isavar{X}{\isacharsemicolon}{\kern0pt}\ {\isasymAnd}\isabound{i}{\isachardot}{\kern0pt}\ \isaconst{free}\ \isabound{i}\ \isavar{c}\ {\isasymLongrightarrow}\ \isabound{i}\ {\isacharbar}{\kern0pt}{\isasymin}{\isacharbar}{\kern0pt}\ \isavar{X}{\isasymrbrakk}\ {\isasymLongrightarrow}\ \isaconst{gzf{\isacharunderscore}{\kern0pt}ent}\ \isavar{gp}\ {\isacharparenleft}{\kern0pt}\isaconst{gset{\isacharunderscore}{\kern0pt}sigW{\isachardot}{\kern0pt}gzTh}\ \isaconst{gzS}\ \isavar{X}\ {\isacharbar}{\kern0pt}{\isasymunion}{\isacharbar}{\kern0pt}\ \isaconst{gset{\isacharunderscore}{\kern0pt}ops{\isachardot}{\kern0pt}gz{\isacharunderscore}{\kern0pt}tr}\ \isaconst{gzEq}\ \isaconst{gzMem}\ \isaconst{gzAll}\ {\isacharbar}{\kern0pt}{\isacharbackquote}{\kern0pt}{\isacharbar}{\kern0pt}\ \isavar{{\isasymGamma}}{\isacharparenright}{\kern0pt}\ {\isacharparenleft}{\kern0pt}\isaconst{gset{\isacharunderscore}{\kern0pt}ops{\isachardot}{\kern0pt}gz{\isacharunderscore}{\kern0pt}tr}\ \isaconst{gzEq}\ \isaconst{gzMem}\ \isaconst{gzAll}\ \isavar{c}{\isacharparenright}{\kern0pt}}%
}%
\SNIP{Hybrids-Paper-Statements:thm:gzf-zf-embed-closed-0}{%
\isakeywordONE{thm}\isamarkupfalse%
\ gzf{\isacharunderscore}{\kern0pt}zf{\isacharunderscore}{\kern0pt}embed{\isacharunderscore}{\kern0pt}closed%
\isanewline%
}%
\SNIP{Hybrids-Paper-Statements:thm:gzf-zf-embed-closed-1}{%
\isa{{\isasymlbrakk}\isaconst{PSati}\ {\isasymin}\ \isavar{gp}{\isacharsemicolon}{\kern0pt}\ \isaconst{PInf}\ {\isasymin}\ \isavar{gp}{\isacharsemicolon}{\kern0pt}\ \isaconst{prf{\isacharunderscore}{\kern0pt}derives{\isachardot}{\kern0pt}valid}\ {\isacharparenleft}{\kern0pt}\isaconst{zf{\isacharunderscore}{\kern0pt}syntax{\isachardot}{\kern0pt}derives}\ {\isasymlbrace}\isaconst{roNot}{\isasymrbrace}\ {\isasymlbrace}\isaconst{roOr}{\isasymrbrace}\ {\isasymlbrace}\isaconst{roEq}{\isasymrbrace}\ {\isadigit{1}}{\isadigit{0}}\ {\isadigit{1}}{\isadigit{1}}\ \isavar{wac}{\isacharparenright}{\kern0pt}\ \isavar{P}{\isacharsemicolon}{\kern0pt}\ \isaconst{zf{\isacharunderscore}{\kern0pt}syntax{\isachardot}{\kern0pt}zz{\isacharunderscore}{\kern0pt}zwf{\isacharunderscore}{\kern0pt}prf}\ {\isasymlbrace}\isaconst{roNot}{\isasymrbrace}\ {\isasymlbrace}\isaconst{roOr}{\isasymrbrace}\ {\isasymlbrace}\isaconst{roEq}{\isasymrbrace}\ {\isadigit{1}}{\isadigit{0}}\ {\isadigit{1}}{\isadigit{1}}\ \isavar{P}{\isacharsemicolon}{\kern0pt}\ \isavar{P}\ {\isasymC}{\isasymlbrakk}{\isacharbraceleft}{\kern0pt}{\isacharbar}{\kern0pt}{\isacharbar}{\kern0pt}{\isacharbraceright}{\kern0pt}\ {\isasymturnstile}\ \isavar{c}{\isasymrbrakk}{\isacharsemicolon}{\kern0pt}\ {\isasymAnd}\isabound{i}{\isachardot}{\kern0pt}\ {\isasymnot}\ \isaconst{free}\ \isabound{i}\ \isavar{c}{\isasymrbrakk}\ {\isasymLongrightarrow}\ \isaconst{gzf{\isacharunderscore}{\kern0pt}ent}\ \isavar{gp}\ {\isacharbraceleft}{\kern0pt}{\isacharbar}{\kern0pt}{\isacharbar}{\kern0pt}{\isacharbraceright}{\kern0pt}\ {\isacharparenleft}{\kern0pt}\isaconst{gset{\isacharunderscore}{\kern0pt}ops{\isachardot}{\kern0pt}gz{\isacharunderscore}{\kern0pt}tr}\ \isaconst{gzEq}\ \isaconst{gzMem}\ \isaconst{gzAll}\ \isavar{c}{\isacharparenright}{\kern0pt}}%
}%
\SNIP{Hybrids-Paper-Statements:thm:gzf-zf-consistency-transfer-0}{%
\isakeywordONE{thm}\isamarkupfalse%
\ gzf{\isacharunderscore}{\kern0pt}zf{\isacharunderscore}{\kern0pt}consistency{\isacharunderscore}{\kern0pt}transfer%
\isanewline%
}%
\SNIP{Hybrids-Paper-Statements:thm:gzf-zf-consistency-transfer-1}{%
\isa{{\isasymlbrakk}\isaconst{PSati}\ {\isasymin}\ \isavar{gp}{\isacharsemicolon}{\kern0pt}\ \isaconst{PInf}\ {\isasymin}\ \isavar{gp}{\isacharsemicolon}{\kern0pt}\ \isaconst{prf{\isacharunderscore}{\kern0pt}derives{\isachardot}{\kern0pt}valid}\ {\isacharparenleft}{\kern0pt}\isaconst{zf{\isacharunderscore}{\kern0pt}syntax{\isachardot}{\kern0pt}derives}\ {\isasymlbrace}\isaconst{roNot}{\isasymrbrace}\ {\isasymlbrace}\isaconst{roOr}{\isasymrbrace}\ {\isasymlbrace}\isaconst{roEq}{\isasymrbrace}\ {\isadigit{1}}{\isadigit{0}}\ {\isadigit{1}}{\isadigit{1}}\ \isavar{wac}{\isacharparenright}{\kern0pt}\ \isavar{P}{\isacharsemicolon}{\kern0pt}\ \isaconst{zf{\isacharunderscore}{\kern0pt}syntax{\isachardot}{\kern0pt}zz{\isacharunderscore}{\kern0pt}zwf{\isacharunderscore}{\kern0pt}prf}\ {\isasymlbrace}\isaconst{roNot}{\isasymrbrace}\ {\isasymlbrace}\isaconst{roOr}{\isasymrbrace}\ {\isasymlbrace}\isaconst{roEq}{\isasymrbrace}\ {\isadigit{1}}{\isadigit{0}}\ {\isadigit{1}}{\isadigit{1}}\ \isavar{P}{\isacharsemicolon}{\kern0pt}\ \isavar{P}\ {\isasymC}{\isasymlbrakk}{\isacharbraceleft}{\kern0pt}{\isacharbar}{\kern0pt}{\isacharbar}{\kern0pt}{\isacharbraceright}{\kern0pt}\ {\isasymturnstile}\ \isactrlbold {\isasymnot}\isactrlbold v\isactrlsub {\isadigit{0}}\ \isactrlbold {\isacharequal}{\kern0pt}\ \isactrlbold v\isactrlsub {\isadigit{0}}{\isasymrbrakk}{\isasymrbrakk}\ {\isasymLongrightarrow}\ \isaconst{gzf{\isacharunderscore}{\kern0pt}ent}\ \isavar{gp}\ {\isacharbraceleft}{\kern0pt}{\isacharbar}{\kern0pt}{\isacharbar}{\kern0pt}{\isacharbraceright}{\kern0pt}\ {\isacharparenleft}{\kern0pt}\isactrlbold {\isadigit{0}}\ \isactrlbold {\isacharequal}{\kern0pt}\ \isactrlbold {\isadigit{1}}{\isacharparenright}{\kern0pt}}%
}%
\SNIP{Hybrids-Paper-Statements:thm:gzf-base-zf-consistency-transfer-0}{%
\isakeywordONE{thm}\isamarkupfalse%
\ gzf{\isacharunderscore}{\kern0pt}base{\isacharunderscore}{\kern0pt}zf{\isacharunderscore}{\kern0pt}consistency{\isacharunderscore}{\kern0pt}transfer%
\isanewline%
}%
\SNIP{Hybrids-Paper-Statements:thm:gzf-base-zf-consistency-transfer-1}{%
\isa{{\isasymnot}\ \isaconst{gzf{\isacharunderscore}{\kern0pt}base{\isacharunderscore}{\kern0pt}ent}\ {\isacharbraceleft}{\kern0pt}{\isacharbar}{\kern0pt}{\isacharbar}{\kern0pt}{\isacharbraceright}{\kern0pt}\ {\isacharparenleft}{\kern0pt}\isactrlbold {\isadigit{0}}\ \isactrlbold {\isacharequal}{\kern0pt}\ \isactrlbold {\isadigit{1}}{\isacharparenright}{\kern0pt}\ {\isasymLongrightarrow}\ {\isasymnexists}\isabound{P}{\isachardot}{\kern0pt}\ \isaconst{prf{\isacharunderscore}{\kern0pt}derives{\isachardot}{\kern0pt}valid}\ {\isacharparenleft}{\kern0pt}\isaconst{zf{\isacharunderscore}{\kern0pt}syntax{\isachardot}{\kern0pt}derives}\ {\isasymlbrace}\isaconst{roNot}{\isasymrbrace}\ {\isasymlbrace}\isaconst{roOr}{\isasymrbrace}\ {\isasymlbrace}\isaconst{roEq}{\isasymrbrace}\ {\isadigit{1}}{\isadigit{0}}\ {\isadigit{1}}{\isadigit{1}}\ \isavar{wac}{\isacharparenright}{\kern0pt}\ \isabound{P}\ {\isasymand}\ \isaconst{zf{\isacharunderscore}{\kern0pt}syntax{\isachardot}{\kern0pt}zz{\isacharunderscore}{\kern0pt}zwf{\isacharunderscore}{\kern0pt}prf}\ {\isasymlbrace}\isaconst{roNot}{\isasymrbrace}\ {\isasymlbrace}\isaconst{roOr}{\isasymrbrace}\ {\isasymlbrace}\isaconst{roEq}{\isasymrbrace}\ {\isadigit{1}}{\isadigit{0}}\ {\isadigit{1}}{\isadigit{1}}\ \isabound{P}\ {\isasymand}\ \isabound{P}\ {\isasymC}{\isasymlbrakk}{\isacharbraceleft}{\kern0pt}{\isacharbar}{\kern0pt}{\isacharbar}{\kern0pt}{\isacharbraceright}{\kern0pt}\ {\isasymturnstile}\ \isactrlbold {\isasymnot}\isactrlbold v\isactrlsub {\isadigit{0}}\ \isactrlbold {\isacharequal}{\kern0pt}\ \isactrlbold v\isactrlsub {\isadigit{0}}{\isasymrbrakk}}%
}%
\SNIP{Hybrids-Paper-Statements:thm:gzf-full-zf-consistency-transfer-0}{%
\isakeywordONE{thm}\isamarkupfalse%
\ gzf{\isacharunderscore}{\kern0pt}full{\isacharunderscore}{\kern0pt}zf{\isacharunderscore}{\kern0pt}consistency{\isacharunderscore}{\kern0pt}transfer%
\isanewline%
}%
\SNIP{Hybrids-Paper-Statements:thm:gzf-full-zf-consistency-transfer-1}{%
\isa{{\isasymnot}\ \isaconst{gzf{\isacharunderscore}{\kern0pt}full{\isacharunderscore}{\kern0pt}ent}\ {\isacharbraceleft}{\kern0pt}{\isacharbar}{\kern0pt}{\isacharbar}{\kern0pt}{\isacharbraceright}{\kern0pt}\ {\isacharparenleft}{\kern0pt}\isactrlbold {\isadigit{0}}\ \isactrlbold {\isacharequal}{\kern0pt}\ \isactrlbold {\isadigit{1}}{\isacharparenright}{\kern0pt}\ {\isasymLongrightarrow}\ {\isasymnexists}\isabound{P}{\isachardot}{\kern0pt}\ \isaconst{prf{\isacharunderscore}{\kern0pt}derives{\isachardot}{\kern0pt}valid}\ {\isacharparenleft}{\kern0pt}\isaconst{zf{\isacharunderscore}{\kern0pt}syntax{\isachardot}{\kern0pt}derives}\ {\isasymlbrace}\isaconst{roNot}{\isasymrbrace}\ {\isasymlbrace}\isaconst{roOr}{\isasymrbrace}\ {\isasymlbrace}\isaconst{roEq}{\isasymrbrace}\ {\isadigit{1}}{\isadigit{0}}\ {\isadigit{1}}{\isadigit{1}}\ \isavar{wac}{\isacharparenright}{\kern0pt}\ \isabound{P}\ {\isasymand}\ \isaconst{zf{\isacharunderscore}{\kern0pt}syntax{\isachardot}{\kern0pt}zz{\isacharunderscore}{\kern0pt}zwf{\isacharunderscore}{\kern0pt}prf}\ {\isasymlbrace}\isaconst{roNot}{\isasymrbrace}\ {\isasymlbrace}\isaconst{roOr}{\isasymrbrace}\ {\isasymlbrace}\isaconst{roEq}{\isasymrbrace}\ {\isadigit{1}}{\isadigit{0}}\ {\isadigit{1}}{\isadigit{1}}\ \isabound{P}\ {\isasymand}\ \isabound{P}\ {\isasymC}{\isasymlbrakk}{\isacharbraceleft}{\kern0pt}{\isacharbar}{\kern0pt}{\isacharbar}{\kern0pt}{\isacharbraceright}{\kern0pt}\ {\isasymturnstile}\ \isactrlbold {\isasymnot}\isactrlbold v\isactrlsub {\isadigit{0}}\ \isactrlbold {\isacharequal}{\kern0pt}\ \isactrlbold v\isactrlsub {\isadigit{0}}{\isasymrbrakk}}%
}%
\SNIP{Hybrids-Paper-Statements:thm:gzf-zf-consistency-transfer-fin-0}{%
\isakeywordONE{thm}\isamarkupfalse%
\ gzf{\isacharunderscore}{\kern0pt}zf{\isacharunderscore}{\kern0pt}consistency{\isacharunderscore}{\kern0pt}transfer{\isacharunderscore}{\kern0pt}fin%
\isanewline%
}%
\SNIP{Hybrids-Paper-Statements:thm:gzf-zf-consistency-transfer-fin-1}{%
\isa{{\isasymlbrakk}\isaconst{PSati}\ {\isasymin}\ \isavar{gp}{\isacharsemicolon}{\kern0pt}\ \isaconst{prf{\isacharunderscore}{\kern0pt}derives{\isachardot}{\kern0pt}valid}\ {\isacharparenleft}{\kern0pt}\isaconst{gz{\isacharunderscore}{\kern0pt}zder}\ {\isacharparenleft}{\kern0pt}{\isasymlambda}{\isacharunderscore}{\kern0pt}{\isachardot}{\kern0pt}\ \isaconst{True}{\isacharparenright}{\kern0pt}\ {\isacharparenleft}{\kern0pt}{\isasymlambda}\isabound{c}{\isachardot}{\kern0pt}\ \isabound{c}\ {\isasymnoteq}\ \isaconst{zf{\isacharunderscore}{\kern0pt}syntax{\isachardot}{\kern0pt}zf{\isacharunderscore}{\kern0pt}inf}\ {\isasymlbrace}\isaconst{roNot}{\isasymrbrace}\ {\isasymlbrace}\isaconst{roOr}{\isasymrbrace}\ {\isasymlbrace}\isaconst{roEq}{\isasymrbrace}\ {\isadigit{1}}{\isadigit{0}}\ {\isadigit{1}}{\isadigit{1}}{\isacharparenright}{\kern0pt}\ \isavar{wac}{\isacharparenright}{\kern0pt}\ \isavar{P}{\isacharsemicolon}{\kern0pt}\ \isaconst{zf{\isacharunderscore}{\kern0pt}syntax{\isachardot}{\kern0pt}zz{\isacharunderscore}{\kern0pt}zwf{\isacharunderscore}{\kern0pt}prf}\ {\isasymlbrace}\isaconst{roNot}{\isasymrbrace}\ {\isasymlbrace}\isaconst{roOr}{\isasymrbrace}\ {\isasymlbrace}\isaconst{roEq}{\isasymrbrace}\ {\isadigit{1}}{\isadigit{0}}\ {\isadigit{1}}{\isadigit{1}}\ \isavar{P}{\isacharsemicolon}{\kern0pt}\ \isavar{P}\ {\isasymC}{\isasymlbrakk}{\isacharbraceleft}{\kern0pt}{\isacharbar}{\kern0pt}{\isacharbar}{\kern0pt}{\isacharbraceright}{\kern0pt}\ {\isasymturnstile}\ \isactrlbold {\isasymnot}\isactrlbold v\isactrlsub {\isadigit{0}}\ \isactrlbold {\isacharequal}{\kern0pt}\ \isactrlbold v\isactrlsub {\isadigit{0}}{\isasymrbrakk}{\isasymrbrakk}\ {\isasymLongrightarrow}\ \isaconst{gzf{\isacharunderscore}{\kern0pt}ent}\ \isavar{gp}\ {\isacharbraceleft}{\kern0pt}{\isacharbar}{\kern0pt}{\isacharbar}{\kern0pt}{\isacharbraceright}{\kern0pt}\ {\isacharparenleft}{\kern0pt}\isactrlbold {\isadigit{0}}\ \isactrlbold {\isacharequal}{\kern0pt}\ \isactrlbold {\isadigit{1}}{\isacharparenright}{\kern0pt}}%
}%
\SNIP{Hybrids-Paper-Statements:thm:gxh-simulation-0}{%
\isakeywordONE{thm}\isamarkupfalse%
\ gxh{\isacharunderscore}{\kern0pt}simulation%
\isanewline%
}%
\SNIP{Hybrids-Paper-Statements:thm:gxh-simulation-1}{%
\isa{\isaconst{gxh{\isacharunderscore}{\kern0pt}hil}\ \isavar{AxS}\ \isavar{X}\ \isavar{ar}\ \isavar{a}\ {\isasymLongrightarrow}\ {\isasymexists}\isabound{P}{\isachardot}{\kern0pt}\ \isaconst{prf{\isacharunderscore}{\kern0pt}derives{\isachardot}{\kern0pt}proves}\ {\isacharparenleft}{\kern0pt}\isaconst{gx{\isacharunderscore}{\kern0pt}zder}\ {\isacharparenleft}{\kern0pt}{\isasymlambda}{\isacharunderscore}{\kern0pt}{\isachardot}{\kern0pt}\ \isaconst{True}{\isacharparenright}{\kern0pt}\ \isavar{AxS}{\isacharparenright}{\kern0pt}\ \isabound{P}\ {\isacharbraceleft}{\kern0pt}{\isacharbar}{\kern0pt}{\isacharbar}{\kern0pt}{\isacharbraceright}{\kern0pt}\ \isavar{a}\ {\isasymand}\ \isaconst{zf{\isacharunderscore}{\kern0pt}syntax{\isachardot}{\kern0pt}zz{\isacharunderscore}{\kern0pt}xwf{\isacharunderscore}{\kern0pt}prf}\ {\isasymlbrace}\isaconst{roNot}{\isasymrbrace}\ {\isasymlbrace}\isaconst{roOr}{\isasymrbrace}\ {\isasymlbrace}\isaconst{roEq}{\isasymrbrace}\ {\isadigit{1}}{\isadigit{0}}\ {\isadigit{1}}{\isadigit{1}}\ \isavar{X}\ \isavar{ar}\ \isabound{P}}%
}%
\SNIP{Hybrids-Paper-Statements:thm:gxh-contra-simulation-0}{%
\isakeywordONE{thm}\isamarkupfalse%
\ gxh{\isacharunderscore}{\kern0pt}contra{\isacharunderscore}{\kern0pt}simulation%
\isanewline%
}%
\SNIP{Hybrids-Paper-Statements:thm:gxh-contra-simulation-1}{%
\isa{\isaconst{gxh{\isacharunderscore}{\kern0pt}incons}\ \isavar{AxS}\ \isavar{X}\ \isavar{ar}\ {\isasymLongrightarrow}\ {\isasymexists}\isabound{P}{\isachardot}{\kern0pt}\ \isaconst{prf{\isacharunderscore}{\kern0pt}derives{\isachardot}{\kern0pt}proves}\ {\isacharparenleft}{\kern0pt}\isaconst{gx{\isacharunderscore}{\kern0pt}zder}\ {\isacharparenleft}{\kern0pt}{\isasymlambda}{\isacharunderscore}{\kern0pt}{\isachardot}{\kern0pt}\ \isaconst{True}{\isacharparenright}{\kern0pt}\ \isavar{AxS}{\isacharparenright}{\kern0pt}\ \isabound{P}\ {\isacharbraceleft}{\kern0pt}{\isacharbar}{\kern0pt}{\isacharbar}{\kern0pt}{\isacharbraceright}{\kern0pt}\ {\isacharparenleft}{\kern0pt}\isactrlbold {\isasymnot}\isactrlbold v\isactrlsub {\isadigit{0}}\ \isactrlbold {\isacharequal}{\kern0pt}\ \isactrlbold v\isactrlsub {\isadigit{0}}{\isacharparenright}{\kern0pt}\ {\isasymand}\ \isaconst{zf{\isacharunderscore}{\kern0pt}syntax{\isachardot}{\kern0pt}zz{\isacharunderscore}{\kern0pt}xwf{\isacharunderscore}{\kern0pt}prf}\ {\isasymlbrace}\isaconst{roNot}{\isasymrbrace}\ {\isasymlbrace}\isaconst{roOr}{\isasymrbrace}\ {\isasymlbrace}\isaconst{roEq}{\isasymrbrace}\ {\isadigit{1}}{\isadigit{0}}\ {\isadigit{1}}{\isadigit{1}}\ \isavar{X}\ \isavar{ar}\ \isabound{P}}%
}%
\SNIP{Hybrids-Paper-Statements:thm:gzf-fin-consistent-0}{%
\isakeywordONE{thm}\isamarkupfalse%
\ gzf{\isacharunderscore}{\kern0pt}fin{\isacharunderscore}{\kern0pt}consistent%
\isanewline%
}%
\SNIP{Hybrids-Paper-Statements:thm:gzf-fin-consistent-1}{%
\isa{\isaconst{PInf}\ {\isasymnotin}\ \isavar{gp}\ {\isasymLongrightarrow}\ {\isasymnot}\ \isaconst{gzf{\isacharunderscore}{\kern0pt}ent}\ \isavar{gp}\ {\isacharbraceleft}{\kern0pt}{\isacharbar}{\kern0pt}{\isacharbar}{\kern0pt}{\isacharbraceright}{\kern0pt}\ {\isacharparenleft}{\kern0pt}\isactrlbold {\isadigit{0}}\ \isactrlbold {\isacharequal}{\kern0pt}\ \isactrlbold {\isadigit{1}}{\isacharparenright}{\kern0pt}}%
}%
\SNIP{Hybrids-Paper-Statements:thm:zf-fin-wf-consistent-0}{%
\isakeywordONE{thm}\isamarkupfalse%
\ zf{\isacharunderscore}{\kern0pt}fin{\isacharunderscore}{\kern0pt}wf{\isacharunderscore}{\kern0pt}consistent%
\isanewline%
}%
\SNIP{Hybrids-Paper-Statements:thm:zf-fin-wf-consistent-1}{%
\isa{{\isasymnexists}\isabound{P}{\isachardot}{\kern0pt}\ \isaconst{prf{\isacharunderscore}{\kern0pt}derives{\isachardot}{\kern0pt}valid}\ {\isacharparenleft}{\kern0pt}\isaconst{gz{\isacharunderscore}{\kern0pt}zder}\ {\isacharparenleft}{\kern0pt}{\isasymlambda}{\isacharunderscore}{\kern0pt}{\isachardot}{\kern0pt}\ \isaconst{True}{\isacharparenright}{\kern0pt}\ {\isacharparenleft}{\kern0pt}{\isasymlambda}\isabound{c}{\isachardot}{\kern0pt}\ \isabound{c}\ {\isasymnoteq}\ \isaconst{zf{\isacharunderscore}{\kern0pt}syntax{\isachardot}{\kern0pt}zf{\isacharunderscore}{\kern0pt}inf}\ {\isasymlbrace}\isaconst{roNot}{\isasymrbrace}\ {\isasymlbrace}\isaconst{roOr}{\isasymrbrace}\ {\isasymlbrace}\isaconst{roEq}{\isasymrbrace}\ {\isadigit{1}}{\isadigit{0}}\ {\isadigit{1}}{\isadigit{1}}{\isacharparenright}{\kern0pt}\ \isavar{wac}{\isacharparenright}{\kern0pt}\ \isabound{P}\ {\isasymand}\ \isaconst{zf{\isacharunderscore}{\kern0pt}syntax{\isachardot}{\kern0pt}zz{\isacharunderscore}{\kern0pt}zwf{\isacharunderscore}{\kern0pt}prf}\ {\isasymlbrace}\isaconst{roNot}{\isasymrbrace}\ {\isasymlbrace}\isaconst{roOr}{\isasymrbrace}\ {\isasymlbrace}\isaconst{roEq}{\isasymrbrace}\ {\isadigit{1}}{\isadigit{0}}\ {\isadigit{1}}{\isadigit{1}}\ \isabound{P}\ {\isasymand}\ \isabound{P}\ {\isasymC}{\isasymlbrakk}{\isacharbraceleft}{\kern0pt}{\isacharbar}{\kern0pt}{\isacharbar}{\kern0pt}{\isacharbraceright}{\kern0pt}\ {\isasymturnstile}\ \isactrlbold {\isasymnot}\isactrlbold v\isactrlsub {\isadigit{0}}\ \isactrlbold {\isacharequal}{\kern0pt}\ \isactrlbold v\isactrlsub {\isadigit{0}}{\isasymrbrakk}}%
}%
\SNIP{Hybrids-Paper-Statements:thm:cz-zf-transfer-internalS-0}{%
\isakeywordONE{thm}\isamarkupfalse%
\ cz{\isacharunderscore}{\kern0pt}zf{\isacharunderscore}{\kern0pt}transfer{\isacharunderscore}{\kern0pt}internalS%
\isanewline%
}%
\SNIP{Hybrids-Paper-Statements:thm:cz-zf-transfer-internalS-1}{%
\isa{{\isasymlbrakk}\isaconst{PNind}\ {\isasymin}\ \isavar{gp}{\isacharsemicolon}{\kern0pt}\ \isaconst{PSati}\ {\isasymin}\ \isavar{gp}{\isacharsemicolon}{\kern0pt}\ \isaconst{PInf}\ {\isasymin}\ \isavar{gp}{\isacharsemicolon}{\kern0pt}\ \isaconst{prf{\isacharunderscore}{\kern0pt}derives{\isachardot}{\kern0pt}valid}\ {\isacharparenleft}{\kern0pt}\isaconst{zf{\isacharunderscore}{\kern0pt}syntax{\isachardot}{\kern0pt}derives}\ {\isasymlbrace}\isaconst{roNot}{\isasymrbrace}\ {\isasymlbrace}\isaconst{roOr}{\isasymrbrace}\ {\isasymlbrace}\isaconst{roEq}{\isasymrbrace}\ {\isadigit{1}}{\isadigit{0}}\ {\isadigit{1}}{\isadigit{1}}\ \isavar{wac}{\isacharparenright}{\kern0pt}\ \isavar{P}{\isacharsemicolon}{\kern0pt}\ \isaconst{zf{\isacharunderscore}{\kern0pt}syntax{\isachardot}{\kern0pt}zz{\isacharunderscore}{\kern0pt}zwf{\isacharunderscore}{\kern0pt}prf}\ {\isasymlbrace}\isaconst{roNot}{\isasymrbrace}\ {\isasymlbrace}\isaconst{roOr}{\isasymrbrace}\ {\isasymlbrace}\isaconst{roEq}{\isasymrbrace}\ {\isadigit{1}}{\isadigit{0}}\ {\isadigit{1}}{\isadigit{1}}\ \isavar{P}{\isacharsemicolon}{\kern0pt}\ \isavar{P}\ {\isasymC}{\isasymlbrakk}{\isacharbraceleft}{\kern0pt}{\isacharbar}{\kern0pt}{\isacharbar}{\kern0pt}{\isacharbraceright}{\kern0pt}\ {\isasymturnstile}\ \isactrlbold {\isasymnot}\isactrlbold v\isactrlsub {\isadigit{0}}\ \isactrlbold {\isacharequal}{\kern0pt}\ \isactrlbold v\isactrlsub {\isadigit{0}}{\isasymrbrakk}{\isasymrbrakk}\ {\isasymLongrightarrow}\ \isaconst{gzf{\isacharunderscore}{\kern0pt}ent}\ \isavar{gp}\ {\isacharbraceleft}{\kern0pt}{\isacharbar}{\kern0pt}{\isacharbar}{\kern0pt}{\isacharbraceright}{\kern0pt}\ {\isacharparenleft}{\kern0pt}\isactrlbold {\isadigit{0}}\ \isactrlbold {\isacharequal}{\kern0pt}\ \isactrlbold {\isadigit{1}}{\isacharparenright}{\kern0pt}}%
}%
\SNIP{Hybrids-Paper-Statements:thm:tc-SC-consistency-transfer-0}{%
\isakeywordONE{thm}\isamarkupfalse%
\ tc{\isacharunderscore}{\kern0pt}SC{\isacharunderscore}{\kern0pt}consistency{\isacharunderscore}{\kern0pt}transfer%
\isanewline%
}%
\SNIP{Hybrids-Paper-Statements:thm:tc-SC-consistency-transfer-1}{%
\isa{{\isasymlbrakk}\isaconst{PSati}\ {\isasymin}\ \isavar{gp}{\isacharsemicolon}{\kern0pt}\ \isaconst{PInf}\ {\isasymin}\ \isavar{gp}{\isacharsemicolon}{\kern0pt}\ \isaconst{PFound}\ {\isasymin}\ \isavar{gp}{\isacharsemicolon}{\kern0pt}\ \isaconst{prf{\isacharunderscore}{\kern0pt}derives{\isachardot}{\kern0pt}valid}\ {\isacharparenleft}{\kern0pt}\isaconst{gx{\isacharunderscore}{\kern0pt}zder}\ {\isacharparenleft}{\kern0pt}{\isasymlambda}{\isacharunderscore}{\kern0pt}{\isachardot}{\kern0pt}\ \isaconst{True}{\isacharparenright}{\kern0pt}\ {\isacharparenleft}{\kern0pt}{\isasymlambda}\isabound{c}{\isachardot}{\kern0pt}\ \isaconst{zf{\isacharunderscore}{\kern0pt}syntax{\isachardot}{\kern0pt}zf{\isacharunderscore}{\kern0pt}axiom}\ {\isasymlbrace}\isaconst{roNot}{\isasymrbrace}\ {\isasymlbrace}\isaconst{roOr}{\isasymrbrace}\ {\isasymlbrace}\isaconst{roEq}{\isasymrbrace}\ {\isadigit{1}}{\isadigit{0}}\ {\isadigit{1}}{\isadigit{1}}\ \isavar{wac}\ \isabound{c}\ {\isasymor}\ \isaconst{tcAx}\ \isabound{c}{\isacharparenright}{\kern0pt}{\isacharparenright}{\kern0pt}\ \isavar{P}{\isacharsemicolon}{\kern0pt}\ \isaconst{zf{\isacharunderscore}{\kern0pt}syntax{\isachardot}{\kern0pt}zz{\isacharunderscore}{\kern0pt}xwf{\isacharunderscore}{\kern0pt}prf}\ {\isasymlbrace}\isaconst{roNot}{\isasymrbrace}\ {\isasymlbrace}\isaconst{roOr}{\isasymrbrace}\ {\isasymlbrace}\isaconst{roEq}{\isasymrbrace}\ {\isadigit{1}}{\isadigit{0}}\ {\isadigit{1}}{\isadigit{1}}\ {\isacharbraceleft}{\kern0pt}{\isadigit{2}}{\isadigit{4}}{\isacharbraceright}{\kern0pt}\ {\isacharparenleft}{\kern0pt}{\isasymlambda}{\isacharunderscore}{\kern0pt}{\isachardot}{\kern0pt}\ {\isadigit{2}}{\isacharparenright}{\kern0pt}\ \isavar{P}{\isacharsemicolon}{\kern0pt}\ \isavar{P}\ {\isasymC}{\isasymlbrakk}{\isacharbraceleft}{\kern0pt}{\isacharbar}{\kern0pt}{\isacharbar}{\kern0pt}{\isacharbraceright}{\kern0pt}\ {\isasymturnstile}\ \isactrlbold {\isasymnot}\isactrlbold v\isactrlsub {\isadigit{0}}\ \isactrlbold {\isacharequal}{\kern0pt}\ \isactrlbold v\isactrlsub {\isadigit{0}}{\isasymrbrakk}{\isasymrbrakk}\ {\isasymLongrightarrow}\ \isaconst{gzf{\isacharunderscore}{\kern0pt}ent}\ \isavar{gp}\ {\isacharbraceleft}{\kern0pt}{\isacharbar}{\kern0pt}{\isacharbar}{\kern0pt}{\isacharbraceright}{\kern0pt}\ {\isacharparenleft}{\kern0pt}\isactrlbold {\isadigit{0}}\ \isactrlbold {\isacharequal}{\kern0pt}\ \isactrlbold {\isadigit{1}}{\isacharparenright}{\kern0pt}}%
}%
\SNIP{Hybrids-Paper-Statements:thm:tu-truth-consistency-transfer-0}{%
\isakeywordONE{thm}\isamarkupfalse%
\ tu{\isacharunderscore}{\kern0pt}truth{\isacharunderscore}{\kern0pt}consistency{\isacharunderscore}{\kern0pt}transfer%
\isanewline%
}%
\SNIP{Hybrids-Paper-Statements:thm:tu-truth-consistency-transfer-1}{%
\isa{{\isasymlbrakk}\isaconst{PSati}\ {\isasymin}\ \isavar{gp}{\isacharsemicolon}{\kern0pt}\ \isaconst{PInf}\ {\isasymin}\ \isavar{gp}{\isacharsemicolon}{\kern0pt}\ \isaconst{PFound}\ {\isasymin}\ \isavar{gp}{\isacharsemicolon}{\kern0pt}\ \isaconst{prf{\isacharunderscore}{\kern0pt}derives{\isachardot}{\kern0pt}valid}\ {\isacharparenleft}{\kern0pt}\isaconst{gx{\isacharunderscore}{\kern0pt}zder}\ {\isacharparenleft}{\kern0pt}{\isasymlambda}{\isacharunderscore}{\kern0pt}{\isachardot}{\kern0pt}\ \isaconst{True}{\isacharparenright}{\kern0pt}\ {\isacharparenleft}{\kern0pt}{\isasymlambda}\isabound{c}{\isachardot}{\kern0pt}\ \isaconst{zf{\isacharunderscore}{\kern0pt}syntax{\isachardot}{\kern0pt}zf{\isacharunderscore}{\kern0pt}axiom}\ {\isasymlbrace}\isaconst{roNot}{\isasymrbrace}\ {\isasymlbrace}\isaconst{roOr}{\isasymrbrace}\ {\isasymlbrace}\isaconst{roEq}{\isasymrbrace}\ {\isadigit{1}}{\isadigit{0}}\ {\isadigit{1}}{\isadigit{1}}\ \isavar{wac}\ \isabound{c}\ {\isasymor}\ \isaconst{tuAx}\ \isabound{c}{\isacharparenright}{\kern0pt}{\isacharparenright}{\kern0pt}\ \isavar{P}{\isacharsemicolon}{\kern0pt}\ \isaconst{zf{\isacharunderscore}{\kern0pt}syntax{\isachardot}{\kern0pt}zz{\isacharunderscore}{\kern0pt}xwf{\isacharunderscore}{\kern0pt}prf}\ {\isasymlbrace}\isaconst{roNot}{\isasymrbrace}\ {\isasymlbrace}\isaconst{roOr}{\isasymrbrace}\ {\isasymlbrace}\isaconst{roEq}{\isasymrbrace}\ {\isadigit{1}}{\isadigit{0}}\ {\isadigit{1}}{\isadigit{1}}\ {\isacharbraceleft}{\kern0pt}{\isadigit{2}}{\isadigit{5}}{\isacharbraceright}{\kern0pt}\ {\isacharparenleft}{\kern0pt}{\isasymlambda}{\isacharunderscore}{\kern0pt}{\isachardot}{\kern0pt}\ {\isadigit{1}}{\isacharparenright}{\kern0pt}\ \isavar{P}{\isacharsemicolon}{\kern0pt}\ \isavar{P}\ {\isasymC}{\isasymlbrakk}{\isacharbraceleft}{\kern0pt}{\isacharbar}{\kern0pt}{\isacharbar}{\kern0pt}{\isacharbraceright}{\kern0pt}\ {\isasymturnstile}\ \isactrlbold {\isasymnot}\isactrlbold v\isactrlsub {\isadigit{0}}\ \isactrlbold {\isacharequal}{\kern0pt}\ \isactrlbold v\isactrlsub {\isadigit{0}}{\isasymrbrakk}{\isasymrbrakk}\ {\isasymLongrightarrow}\ \isaconst{gzf{\isacharunderscore}{\kern0pt}ent}\ \isavar{gp}\ {\isacharbraceleft}{\kern0pt}{\isacharbar}{\kern0pt}{\isacharbar}{\kern0pt}{\isacharbraceright}{\kern0pt}\ {\isacharparenleft}{\kern0pt}\isactrlbold {\isadigit{0}}\ \isactrlbold {\isacharequal}{\kern0pt}\ \isactrlbold {\isadigit{1}}{\isacharparenright}{\kern0pt}}%
}%
\SNIP{Hybrids-Paper-Statements:thm:gml-sets-rel-consistent-0}{%
\isakeywordONE{thm}\isamarkupfalse%
\ gml{\isacharunderscore}{\kern0pt}sets{\isacharunderscore}{\kern0pt}rel{\isacharunderscore}{\kern0pt}consistent%
\isanewline%
}%
\SNIP{Hybrids-Paper-Statements:thm:gml-sets-rel-consistent-1}{%
\isa{{\isasymnot}\ \isaconst{gzf{\isacharunderscore}{\kern0pt}ent}\ {\isacharbraceleft}{\kern0pt}\isaconst{PInf}{\isacharbraceright}{\kern0pt}\ {\isacharbraceleft}{\kern0pt}{\isacharbar}{\kern0pt}{\isacharbar}{\kern0pt}{\isacharbraceright}{\kern0pt}\ {\isacharparenleft}{\kern0pt}\isactrlbold {\isadigit{0}}\ \isactrlbold {\isacharequal}{\kern0pt}\ \isactrlbold {\isadigit{1}}{\isacharparenright}{\kern0pt}\ {\isasymLongrightarrow}\ {\isasymnot}\ \isaconst{gml{\isacharunderscore}{\kern0pt}der}\ {\isacharparenleft}{\kern0pt}\isaconst{JEl}\ {\isacharbrackleft}{\kern0pt}{\isacharbrackright}{\kern0pt}\ \isavar{c}\ {\isacharparenleft}{\kern0pt}\isaconst{gmlFin}\ {\isadigit{0}}{\isacharparenright}{\kern0pt}{\isacharparenright}{\kern0pt}\isasep\isanewline%
}%
\SNIP{Hybrids-Paper-Statements:thm:gml-sets-rel-consistent-2}{%
{\isasymnot}\ \isaconst{gzf{\isacharunderscore}{\kern0pt}ent}\ {\isacharbraceleft}{\kern0pt}\isaconst{PInf}{\isacharbraceright}{\kern0pt}\ {\isacharbraceleft}{\kern0pt}{\isacharbar}{\kern0pt}{\isacharbar}{\kern0pt}{\isacharbraceright}{\kern0pt}\ {\isacharparenleft}{\kern0pt}\isactrlbold {\isadigit{0}}\ \isactrlbold {\isacharequal}{\kern0pt}\ \isactrlbold {\isadigit{1}}{\isacharparenright}{\kern0pt}\ {\isasymLongrightarrow}\ {\isasymnot}\ \isaconst{gml{\isacharunderscore}{\kern0pt}der}\ {\isacharparenleft}{\kern0pt}\isaconst{JElEq}\ {\isacharbrackleft}{\kern0pt}{\isacharbrackright}{\kern0pt}\ \isaconst{gmlZero}\ {\isacharparenleft}{\kern0pt}\isaconst{gmlSuc}\ \isaconst{gmlZero}{\isacharparenright}{\kern0pt}\ \isaconst{gmlNat}{\isacharparenright}{\kern0pt}}%
}%
\SNIP{Hybrids-Paper-Statements:thm:gml-fin0-ent-0}{%
\isakeywordONE{thm}\isamarkupfalse%
\ gml{\isacharunderscore}{\kern0pt}fin{\isadigit{0}}{\isacharunderscore}{\kern0pt}ent%
\isanewline%
}%
\SNIP{Hybrids-Paper-Statements:thm:gml-fin0-ent-1}{%
\isa{{\isasymlbrakk}\isaconst{PInf}\ {\isasymin}\ \isavar{gp}{\isacharsemicolon}{\kern0pt}\ \isaconst{gml{\isacharunderscore}{\kern0pt}der}\ {\isacharparenleft}{\kern0pt}\isaconst{JEl}\ {\isacharbrackleft}{\kern0pt}{\isacharbrackright}{\kern0pt}\ \isavar{c}\ {\isacharparenleft}{\kern0pt}\isaconst{gmlFin}\ {\isadigit{0}}{\isacharparenright}{\kern0pt}{\isacharparenright}{\kern0pt}{\isasymrbrakk}\ {\isasymLongrightarrow}\ \isaconst{gzf{\isacharunderscore}{\kern0pt}ent}\ \isavar{gp}\ {\isacharbraceleft}{\kern0pt}{\isacharbar}{\kern0pt}{\isacharbar}{\kern0pt}{\isacharbraceright}{\kern0pt}\ {\isacharparenleft}{\kern0pt}\isactrlbold {\isadigit{0}}\ \isactrlbold {\isacharequal}{\kern0pt}\ \isactrlbold {\isadigit{1}}{\isacharparenright}{\kern0pt}}%
}%
\SNIP{Hybrids-Paper-Statements:thm:gml-01-ent-0}{%
\isakeywordONE{thm}\isamarkupfalse%
\ gml{\isacharunderscore}{\kern0pt}{\isadigit{0}}{\isadigit{1}}{\isacharunderscore}{\kern0pt}ent%
\isanewline%
}%
\SNIP{Hybrids-Paper-Statements:thm:gml-01-ent-1}{%
\isa{{\isasymlbrakk}\isaconst{PInf}\ {\isasymin}\ \isavar{gp}{\isacharsemicolon}{\kern0pt}\ \isaconst{gml{\isacharunderscore}{\kern0pt}der}\ {\isacharparenleft}{\kern0pt}\isaconst{JElEq}\ {\isacharbrackleft}{\kern0pt}{\isacharbrackright}{\kern0pt}\ \isaconst{gmlZero}\ {\isacharparenleft}{\kern0pt}\isaconst{gmlSuc}\ \isaconst{gmlZero}{\isacharparenright}{\kern0pt}\ \isaconst{gmlNat}{\isacharparenright}{\kern0pt}{\isasymrbrakk}\ {\isasymLongrightarrow}\ \isaconst{gzf{\isacharunderscore}{\kern0pt}ent}\ \isavar{gp}\ {\isacharbraceleft}{\kern0pt}{\isacharbar}{\kern0pt}{\isacharbar}{\kern0pt}{\isacharbraceright}{\kern0pt}\ {\isacharparenleft}{\kern0pt}\isactrlbold {\isadigit{0}}\ \isactrlbold {\isacharequal}{\kern0pt}\ \isactrlbold {\isadigit{1}}{\isacharparenright}{\kern0pt}}%
}%
\SNIP{Hybrids-Paper-Statements:thm:gtg-ax-0}{%
\isakeywordONE{thm}\isamarkupfalse%
\ gtg{\isacharunderscore}{\kern0pt}ax{\isachardot}{\kern0pt}simps%
\isanewline%
}%
\SNIP{Hybrids-Paper-Statements:thm:gtg-ax-1}{%
\isa{\isaconst{gtg{\isacharunderscore}{\kern0pt}ax}\ {\isacharparenleft}{\kern0pt}\isaconst{TwN}\ {\isadigit{0}}{\isacharparenright}{\kern0pt}\ {\isacharequal}{\kern0pt}\ {\isacharbraceleft}{\kern0pt}{\isacharbar}{\kern0pt}{\isacharbar}{\kern0pt}{\isacharbraceright}{\kern0pt}\isasep\isanewline%
}%
\SNIP{Hybrids-Paper-Statements:thm:gtg-ax-2}{%
\isaconst{gtg{\isacharunderscore}{\kern0pt}ax}\ {\isacharparenleft}{\kern0pt}\isaconst{TwN}\ {\isacharparenleft}{\kern0pt}\isaconst{Suc}\ \isavar{k}{\isacharparenright}{\kern0pt}{\isacharparenright}{\kern0pt}\ {\isacharequal}{\kern0pt}\ {\isacharbraceleft}{\kern0pt}{\isacharbar}{\kern0pt}\isaconst{gset{\isacharunderscore}{\kern0pt}ops{\isachardot}{\kern0pt}gtg{\isacharunderscore}{\kern0pt}T}\ \isaconst{gzEq}\ \isaconst{gzMem}\ \isaconst{gzAll}\ \isavar{k}{\isacharbar}{\kern0pt}{\isacharbraceright}{\kern0pt}\isasep\isanewline%
}%
\SNIP{Hybrids-Paper-Statements:thm:gtg-ax-3}{%
\isaconst{gtg{\isacharunderscore}{\kern0pt}ax}\ \isaconst{TwA}\ {\isacharequal}{\kern0pt}\ {\isacharbraceleft}{\kern0pt}{\isacharbar}{\kern0pt}\isaconst{gset{\isacharunderscore}{\kern0pt}ops{\isachardot}{\kern0pt}gtg{\isacharunderscore}{\kern0pt}A}\ \isaconst{gzEq}\ \isaconst{gzMem}\ \isaconst{gzAll}{\isacharbar}{\kern0pt}{\isacharbraceright}{\kern0pt}}%
}%
\SNIP{Hybrids-Paper-Statements:thm:gtg-ent-def-0}{%
\isakeywordONE{thm}\isamarkupfalse%
\ gtg{\isacharunderscore}{\kern0pt}ent{\isacharunderscore}{\kern0pt}def%
\isanewline%
}%
\SNIP{Hybrids-Paper-Statements:thm:gtg-ent-def-1}{%
\isa{\isaconst{gtg{\isacharunderscore}{\kern0pt}ent}\ \isavar{gp}\ \isavar{lv}\ {\isasymequiv}\ \isaconst{gtg{\isacharunderscore}{\kern0pt}sh}\ {\isacharparenleft}{\kern0pt}\isaconst{gtg{\isacharunderscore}{\kern0pt}ax}\ \isavar{lv}{\isacharparenright}{\kern0pt}\ {\isacharparenleft}{\kern0pt}\isaconst{gzf{\isacharunderscore}{\kern0pt}ent}\ \isavar{gp}{\isacharparenright}{\kern0pt}}%
}%
\SNIP{Hybrids-Paper-Statements:thm:gtg-ent-iff-0}{%
\isakeywordONE{thm}\isamarkupfalse%
\ gtg{\isacharunderscore}{\kern0pt}ent{\isacharunderscore}{\kern0pt}iff%
\isanewline%
}%
\SNIP{Hybrids-Paper-Statements:thm:gtg-ent-iff-1}{%
\isa{\isaconst{gtg{\isacharunderscore}{\kern0pt}ent}\ \isavar{gp}\ \isavar{lv}\ \isavar{{\isasymGamma}}\ \isavar{c}\ {\isacharequal}{\kern0pt}\ \isaconst{gzf{\isacharunderscore}{\kern0pt}ent}\ \isavar{gp}\ {\isacharparenleft}{\kern0pt}\isaconst{gtg{\isacharunderscore}{\kern0pt}ax}\ \isavar{lv}\ {\isacharbar}{\kern0pt}{\isasymunion}{\isacharbar}{\kern0pt}\ \isavar{{\isasymGamma}}{\isacharparenright}{\kern0pt}\ \isavar{c}}%
}%
\SNIP{Hybrids-Paper-Statements:thm:gtg-zero-eq-0}{%
\isakeywordONE{thm}\isamarkupfalse%
\ gtg{\isacharunderscore}{\kern0pt}zero{\isacharunderscore}{\kern0pt}eq%
\isanewline%
}%
\SNIP{Hybrids-Paper-Statements:thm:gtg-zero-eq-1}{%
\isa{\isaconst{gtg{\isacharunderscore}{\kern0pt}ent}\ \isavar{gp}\ {\isacharparenleft}{\kern0pt}\isaconst{TwN}\ {\isadigit{0}}{\isacharparenright}{\kern0pt}\ {\isacharequal}{\kern0pt}\ \isaconst{gzf{\isacharunderscore}{\kern0pt}ent}\ \isavar{gp}}%
}%
\SNIP{Hybrids-Paper-Statements:thm:gtg-of-gzf-0}{%
\isakeywordONE{thm}\isamarkupfalse%
\ gtg{\isacharunderscore}{\kern0pt}of{\isacharunderscore}{\kern0pt}gzf%
\isanewline%
}%
\SNIP{Hybrids-Paper-Statements:thm:gtg-of-gzf-1}{%
\isa{\isaconst{gzf{\isacharunderscore}{\kern0pt}ent}\ \isavar{gp}\ \isavar{{\isasymGamma}}\ \isavar{c}\ {\isasymLongrightarrow}\ \isaconst{gtg{\isacharunderscore}{\kern0pt}ent}\ \isavar{gp}\ \isavar{lv}\ \isavar{{\isasymGamma}}\ \isavar{c}}%
}%
\SNIP{Hybrids-Paper-Statements:thm:gtg-mono-0}{%
\isakeywordONE{thm}\isamarkupfalse%
\ gtg{\isacharunderscore}{\kern0pt}mono%
\isanewline%
}%
\SNIP{Hybrids-Paper-Statements:thm:gtg-mono-1}{%
\isa{{\isasymlbrakk}\isaconst{gtg{\isacharunderscore}{\kern0pt}le}\ \isavar{lv}\ \isavar{lv{\isacharprime}{\kern0pt}}{\isacharsemicolon}{\kern0pt}\ \isaconst{gzf{\isacharunderscore}{\kern0pt}le}\ \isavar{gp}\ \isavar{gq}{\isacharsemicolon}{\kern0pt}\ \isaconst{gtg{\isacharunderscore}{\kern0pt}ent}\ \isavar{gp}\ \isavar{lv}\ \isavar{{\isasymGamma}}\ \isavar{c}{\isasymrbrakk}\ {\isasymLongrightarrow}\ \isaconst{gtg{\isacharunderscore}{\kern0pt}ent}\ \isavar{gq}\ \isavar{lv{\isacharprime}{\kern0pt}}\ \isavar{{\isasymGamma}}\ \isavar{c}}%
}%
\SNIP{Hybrids-Paper-Statements:thm:gtg-consistent-N-0}{%
\isakeywordONE{thm}\isamarkupfalse%
\ gtg{\isacharunderscore}{\kern0pt}consistent{\isacharunderscore}{\kern0pt}N%
\isanewline%
}%
\SNIP{Hybrids-Paper-Statements:thm:gtg-consistent-N-1}{%
\isa{\isaconst{gtg{\isacharunderscore}{\kern0pt}modelN}\ \isavar{mem}\ \isavar{memp}\ \isavar{mpair}\ \isavar{muni}\ \isavar{mpow}\ \isavar{mrep}\ \isavar{msep}\ \isavar{momg}\ \isavar{mch}\ \isavar{gzh}\ \isavar{gzv}\ \isavar{n}\ {\isasymLongrightarrow}\ {\isasymnot}\ \isaconst{gtg{\isacharunderscore}{\kern0pt}ent}\ \isavar{gp}\ {\isacharparenleft}{\kern0pt}\isaconst{TwN}\ \isavar{n}{\isacharparenright}{\kern0pt}\ {\isacharbraceleft}{\kern0pt}{\isacharbar}{\kern0pt}{\isacharbar}{\kern0pt}{\isacharbraceright}{\kern0pt}\ {\isacharparenleft}{\kern0pt}\isactrlbold {\isadigit{0}}\ \isactrlbold {\isacharequal}{\kern0pt}\ \isactrlbold {\isadigit{1}}{\isacharparenright}{\kern0pt}}%
}%
\SNIP{Hybrids-Paper-Statements:thm:gtg-consistent-A-0}{%
\isakeywordONE{thm}\isamarkupfalse%
\ gtg{\isacharunderscore}{\kern0pt}consistent{\isacharunderscore}{\kern0pt}A%
\isanewline%
}%
\SNIP{Hybrids-Paper-Statements:thm:gtg-consistent-A-1}{%
\isa{\isaconst{gtg{\isacharunderscore}{\kern0pt}modelA}\ \isavar{mem}\ \isavar{memp}\ \isavar{mpair}\ \isavar{muni}\ \isavar{mpow}\ \isavar{mrep}\ \isavar{msep}\ \isavar{momg}\ \isavar{mch}\ \isavar{gzh}\ \isavar{gzv}\ {\isasymLongrightarrow}\ {\isasymnot}\ \isaconst{gtg{\isacharunderscore}{\kern0pt}ent}\ \isavar{gp}\ \isavar{lv}\ {\isacharbraceleft}{\kern0pt}{\isacharbar}{\kern0pt}{\isacharbar}{\kern0pt}{\isacharbraceright}{\kern0pt}\ {\isacharparenleft}{\kern0pt}\isactrlbold {\isadigit{0}}\ \isactrlbold {\isacharequal}{\kern0pt}\ \isactrlbold {\isadigit{1}}{\isacharparenright}{\kern0pt}}%
}%
\SNIP{Hybrids-Paper-Statements:thm:gtg-zero-fin-consistent-0}{%
\isakeywordONE{thm}\isamarkupfalse%
\ gtg{\isacharunderscore}{\kern0pt}zero{\isacharunderscore}{\kern0pt}fin{\isacharunderscore}{\kern0pt}consistent%
\isanewline%
}%
\SNIP{Hybrids-Paper-Statements:thm:gtg-zero-fin-consistent-1}{%
\isa{\isaconst{PInf}\ {\isasymnotin}\ \isavar{gp}\ {\isasymLongrightarrow}\ {\isasymnot}\ \isaconst{gtg{\isacharunderscore}{\kern0pt}ent}\ \isavar{gp}\ {\isacharparenleft}{\kern0pt}\isaconst{TwN}\ {\isadigit{0}}{\isacharparenright}{\kern0pt}\ {\isacharbraceleft}{\kern0pt}{\isacharbar}{\kern0pt}{\isacharbar}{\kern0pt}{\isacharbraceright}{\kern0pt}\ {\isacharparenleft}{\kern0pt}\isactrlbold {\isadigit{0}}\ \isactrlbold {\isacharequal}{\kern0pt}\ \isactrlbold {\isadigit{1}}{\isacharparenright}{\kern0pt}}%
}%
\SNIP{Hybrids-Paper-Statements:thm:gtg-rz-0}{%
\isakeywordONE{thm}\isamarkupfalse%
\ gtg{\isacharunderscore}{\kern0pt}rz{\isachardot}{\kern0pt}simps%
\isanewline%
}%
\SNIP{Hybrids-Paper-Statements:thm:gtg-rz-1}{%
\isa{\isaconst{gtg{\isacharunderscore}{\kern0pt}rz}\ \isavar{k}\ {\isacharparenleft}{\kern0pt}\isaconst{trmVar}\ \isavar{v}{\isacharparenright}{\kern0pt}\ {\isacharequal}{\kern0pt}\ \isaconst{trmVar}\ \isavar{v}\isasep\isanewline%
}%
\SNIP{Hybrids-Paper-Statements:thm:gtg-rz-2}{%
\isaconst{gtg{\isacharunderscore}{\kern0pt}rz}\ \isavar{k}\ {\isacharparenleft}{\kern0pt}\isaconst{trmOpr}\ \isavar{c}\ \isavar{nb}\ \isavar{ts}{\isacharparenright}{\kern0pt}\ {\isacharequal}{\kern0pt}\ {\isacharparenleft}{\kern0pt}case\ \isavar{ts}\ of\ {\isacharbrackleft}{\kern0pt}{\isacharbrackright}{\kern0pt}\ {\isasymRightarrow}\ \isaconst{trmOpr}\ \isavar{c}\ \isavar{nb}\ \isavar{ts}\ {\isacharbar}{\kern0pt}\ {\isacharbrackleft}{\kern0pt}\isabound{x}{\isacharbrackright}{\kern0pt}\ {\isasymRightarrow}\ if\ \isavar{c}\ {\isacharequal}{\kern0pt}\ {\isadigit{1}}{\isadigit{1}}\ {\isasymand}\ \isavar{nb}\ {\isacharequal}{\kern0pt}\ {\isadigit{1}}\ then\ \isaconst{trm{\isacharunderscore}{\kern0pt}all{\isacharunderscore}{\kern0pt}prim{\isachardot}{\kern0pt}trmAll}\ {\isadigit{1}}{\isadigit{1}}\ {\isacharparenleft}{\kern0pt}\isactrlbold {\isasymnot}\isaconst{trm{\isacharunderscore}{\kern0pt}rel{\isadigit{2}}{\isacharunderscore}{\kern0pt}prim{\isachardot}{\kern0pt}trmRel}\ {\isadigit{1}}{\isadigit{0}}\ \isactrlbold v\isactrlsub {\isadigit{0}}\ {\isacharparenleft}{\kern0pt}\isaconst{trmVar}\ {\isacharparenleft}{\kern0pt}\isaconst{Suc}\ \isavar{k}{\isacharparenright}{\kern0pt}{\isacharparenright}{\kern0pt}\ \isactrlbold {\isasymor}\ \isaconst{gtg{\isacharunderscore}{\kern0pt}rz}\ {\isacharparenleft}{\kern0pt}\isaconst{Suc}\ \isavar{k}{\isacharparenright}{\kern0pt}\ \isabound{x}{\isacharparenright}{\kern0pt}\ else\ \isaconst{trmOpr}\ \isavar{c}\ \isavar{nb}\ {\isacharbrackleft}{\kern0pt}\isaconst{gtg{\isacharunderscore}{\kern0pt}rz}\ \isavar{k}\ \isabound{x}{\isacharbrackright}{\kern0pt}\ {\isacharbar}{\kern0pt}\ {\isacharbrackleft}{\kern0pt}\isabound{x}{\isacharcomma}{\kern0pt}\ \isabound{y}{\isacharbrackright}{\kern0pt}\ {\isasymRightarrow}\ \isaconst{trmOpr}\ \isavar{c}\ \isavar{nb}\ {\isacharbrackleft}{\kern0pt}\isaconst{gtg{\isacharunderscore}{\kern0pt}rz}\ \isavar{k}\ \isabound{x}{\isacharcomma}{\kern0pt}\ \isaconst{gtg{\isacharunderscore}{\kern0pt}rz}\ \isavar{k}\ \isabound{y}{\isacharbrackright}{\kern0pt}\ {\isacharbar}{\kern0pt}\ \isabound{x}\ {\isacharhash}{\kern0pt}\ \isabound{y}\ {\isacharhash}{\kern0pt}\ \isabound{ac}\ {\isacharhash}{\kern0pt}\ \isabound{list}\ {\isasymRightarrow}\ \isaconst{trmOpr}\ \isavar{c}\ \isavar{nb}\ \isavar{ts}{\isacharparenright}{\kern0pt}}%
}%
\SNIP{Hybrids-Paper-Statements:thm:gtg-zfax-0}{%
\isakeywordONE{thm}\isamarkupfalse%
\ gtg{\isacharunderscore}{\kern0pt}zfax{\isachardot}{\kern0pt}intros%
\isanewline%
}%
\SNIP{Hybrids-Paper-Statements:thm:gtg-zfax-1}{%
\isa{\isaconst{gtg{\isacharunderscore}{\kern0pt}zfax}\ {\isacharparenleft}{\kern0pt}\isaconst{zf{\isacharunderscore}{\kern0pt}syntax{\isachardot}{\kern0pt}zf{\isacharunderscore}{\kern0pt}ext}\ {\isasymlbrace}\isaconst{roNot}{\isasymrbrace}\ {\isasymlbrace}\isaconst{roOr}{\isasymrbrace}\ {\isasymlbrace}\isaconst{roEq}{\isasymrbrace}\ {\isadigit{1}}{\isadigit{0}}\ {\isadigit{1}}{\isadigit{1}}{\isacharparenright}{\kern0pt}\isasep\isanewline%
}%
\SNIP{Hybrids-Paper-Statements:thm:gtg-zfax-2}{%
\isaconst{gtg{\isacharunderscore}{\kern0pt}zfax}\ {\isacharparenleft}{\kern0pt}\isaconst{zf{\isacharunderscore}{\kern0pt}syntax{\isachardot}{\kern0pt}zf{\isacharunderscore}{\kern0pt}pair}\ {\isasymlbrace}\isaconst{roNot}{\isasymrbrace}\ {\isasymlbrace}\isaconst{roOr}{\isasymrbrace}\ {\isasymlbrace}\isaconst{roEq}{\isasymrbrace}\ {\isadigit{1}}{\isadigit{0}}\ {\isadigit{1}}{\isadigit{1}}{\isacharparenright}{\kern0pt}\isasep\isanewline%
}%
\SNIP{Hybrids-Paper-Statements:thm:gtg-zfax-3}{%
\isaconst{gtg{\isacharunderscore}{\kern0pt}zfax}\ {\isacharparenleft}{\kern0pt}\isaconst{zf{\isacharunderscore}{\kern0pt}syntax{\isachardot}{\kern0pt}zf{\isacharunderscore}{\kern0pt}union}\ {\isasymlbrace}\isaconst{roNot}{\isasymrbrace}\ {\isasymlbrace}\isaconst{roOr}{\isasymrbrace}\ {\isadigit{1}}{\isadigit{0}}\ {\isadigit{1}}{\isadigit{1}}{\isacharparenright}{\kern0pt}\isasep\isanewline%
}%
\SNIP{Hybrids-Paper-Statements:thm:gtg-zfax-4}{%
\isaconst{gtg{\isacharunderscore}{\kern0pt}zfax}\ {\isacharparenleft}{\kern0pt}\isaconst{zf{\isacharunderscore}{\kern0pt}syntax{\isachardot}{\kern0pt}zf{\isacharunderscore}{\kern0pt}pow}\ {\isasymlbrace}\isaconst{roNot}{\isasymrbrace}\ {\isasymlbrace}\isaconst{roOr}{\isasymrbrace}\ {\isadigit{1}}{\isadigit{0}}\ {\isadigit{1}}{\isadigit{1}}{\isacharparenright}{\kern0pt}\isasep\isanewline%
}%
\SNIP{Hybrids-Paper-Statements:thm:gtg-zfax-5}{%
\isaconst{gtg{\isacharunderscore}{\kern0pt}zfax}\ {\isacharparenleft}{\kern0pt}\isaconst{zf{\isacharunderscore}{\kern0pt}syntax{\isachardot}{\kern0pt}zf{\isacharunderscore}{\kern0pt}inf}\ {\isasymlbrace}\isaconst{roNot}{\isasymrbrace}\ {\isasymlbrace}\isaconst{roOr}{\isasymrbrace}\ {\isasymlbrace}\isaconst{roEq}{\isasymrbrace}\ {\isadigit{1}}{\isadigit{0}}\ {\isadigit{1}}{\isadigit{1}}{\isacharparenright}{\kern0pt}\isasep\isanewline%
}%
\SNIP{Hybrids-Paper-Statements:thm:gtg-zfax-6}{%
\isaconst{gtg{\isacharunderscore}{\kern0pt}zfax}\ {\isacharparenleft}{\kern0pt}\isaconst{zf{\isacharunderscore}{\kern0pt}syntax{\isachardot}{\kern0pt}zf{\isacharunderscore}{\kern0pt}found}\ {\isasymlbrace}\isaconst{roNot}{\isasymrbrace}\ {\isasymlbrace}\isaconst{roOr}{\isasymrbrace}\ {\isadigit{1}}{\isadigit{0}}\ {\isadigit{1}}{\isadigit{1}}{\isacharparenright}{\kern0pt}\isasep\isanewline%
}%
\SNIP{Hybrids-Paper-Statements:thm:gtg-zfax-7}{%
{\isasymlbrakk}\isaconst{zf{\isacharunderscore}{\kern0pt}syntax{\isachardot}{\kern0pt}zz{\isacharunderscore}{\kern0pt}zwf}\ {\isasymlbrace}\isaconst{roNot}{\isasymrbrace}\ {\isasymlbrace}\isaconst{roOr}{\isasymrbrace}\ {\isasymlbrace}\isaconst{roEq}{\isasymrbrace}\ {\isadigit{1}}{\isadigit{0}}\ {\isadigit{1}}{\isadigit{1}}\ \isavar{{\isasymphi}}{\isacharsemicolon}{\kern0pt}\ \isaconst{fresh}\ {\isacharparenleft}{\kern0pt}\isaconst{Suc}\ \isavar{m}{\isacharparenright}{\kern0pt}\ \isavar{{\isasymphi}}{\isasymrbrakk}\ {\isasymLongrightarrow}\ \isaconst{gtg{\isacharunderscore}{\kern0pt}zfax}\ {\isacharparenleft}{\kern0pt}\isaconst{gtg{\isacharunderscore}{\kern0pt}zcl}\ \isavar{m}\ {\isacharparenleft}{\kern0pt}\isaconst{zf{\isacharunderscore}{\kern0pt}syntax{\isachardot}{\kern0pt}zf{\isacharunderscore}{\kern0pt}sep}\ {\isasymlbrace}\isaconst{roNot}{\isasymrbrace}\ {\isasymlbrace}\isaconst{roOr}{\isasymrbrace}\ {\isadigit{1}}{\isadigit{0}}\ {\isadigit{1}}{\isadigit{1}}\ \isavar{{\isasymphi}}{\isacharparenright}{\kern0pt}{\isacharparenright}{\kern0pt}\isasep\isanewline%
}%
\SNIP{Hybrids-Paper-Statements:thm:gtg-zfax-8}{%
{\isasymlbrakk}\isaconst{zf{\isacharunderscore}{\kern0pt}syntax{\isachardot}{\kern0pt}zz{\isacharunderscore}{\kern0pt}zwf}\ {\isasymlbrace}\isaconst{roNot}{\isasymrbrace}\ {\isasymlbrace}\isaconst{roOr}{\isasymrbrace}\ {\isasymlbrace}\isaconst{roEq}{\isasymrbrace}\ {\isadigit{1}}{\isadigit{0}}\ {\isadigit{1}}{\isadigit{1}}\ \isavar{{\isasymphi}}{\isacharsemicolon}{\kern0pt}\ \isaconst{fresh}\ {\isacharparenleft}{\kern0pt}\isaconst{Suc}\ {\isacharparenleft}{\kern0pt}\isaconst{Suc}\ \isavar{m}{\isacharparenright}{\kern0pt}{\isacharparenright}{\kern0pt}\ \isavar{{\isasymphi}}{\isasymrbrakk}\ {\isasymLongrightarrow}\ \isaconst{gtg{\isacharunderscore}{\kern0pt}zfax}\ {\isacharparenleft}{\kern0pt}\isaconst{gtg{\isacharunderscore}{\kern0pt}zcl}\ \isavar{m}\ {\isacharparenleft}{\kern0pt}\isaconst{zf{\isacharunderscore}{\kern0pt}syntax{\isachardot}{\kern0pt}zf{\isacharunderscore}{\kern0pt}rep}\ {\isasymlbrace}\isaconst{roNot}{\isasymrbrace}\ {\isasymlbrace}\isaconst{roOr}{\isasymrbrace}\ {\isasymlbrace}\isaconst{roEq}{\isasymrbrace}\ {\isadigit{1}}{\isadigit{0}}\ {\isadigit{1}}{\isadigit{1}}\ \isavar{{\isasymphi}}{\isacharparenright}{\kern0pt}{\isacharparenright}{\kern0pt}}%
}%
\SNIP{Hybrids-Paper-Statements:thm:gtg-zfcax-def-0}{%
\isakeywordONE{thm}\isamarkupfalse%
\ gtg{\isacharunderscore}{\kern0pt}zfcax{\isacharunderscore}{\kern0pt}def%
\isanewline%
}%
\SNIP{Hybrids-Paper-Statements:thm:gtg-zfcax-def-1}{%
\isa{\isaconst{gtg{\isacharunderscore}{\kern0pt}zfcax}\ \isavar{ax}\ {\isasymequiv}\ \isaconst{gtg{\isacharunderscore}{\kern0pt}zfax}\ \isavar{ax}\ {\isasymor}\ \isavar{ax}\ {\isacharequal}{\kern0pt}\ \isaconst{zf{\isacharunderscore}{\kern0pt}syntax{\isachardot}{\kern0pt}zf{\isacharunderscore}{\kern0pt}ac}\ {\isasymlbrace}\isaconst{roNot}{\isasymrbrace}\ {\isasymlbrace}\isaconst{roOr}{\isasymrbrace}\ {\isasymlbrace}\isaconst{roEq}{\isasymrbrace}\ {\isadigit{1}}{\isadigit{0}}\ {\isadigit{1}}{\isadigit{1}}}%
}%
\SNIP{Hybrids-Paper-Statements:thm:gtg-cRM-def-0}{%
\isakeywordONE{thm}\isamarkupfalse%
\ gtg{\isacharunderscore}{\kern0pt}cRM{\isacharunderscore}{\kern0pt}def%
\isanewline%
}%
\SNIP{Hybrids-Paper-Statements:thm:gtg-cRM-def-1}{%
\isa{\isaconst{gtg{\isacharunderscore}{\kern0pt}cRM}\ \isavar{k}\ \isavar{ax}\ {\isasymequiv}\ \isactrlbold {\isasymnot}\isaconst{trm{\isacharunderscore}{\kern0pt}all{\isacharunderscore}{\kern0pt}prim{\isachardot}{\kern0pt}trmAll}\ {\isadigit{1}}{\isadigit{1}}\ {\isacharparenleft}{\kern0pt}\isactrlbold {\isasymnot}{\isacharparenleft}{\kern0pt}\isaconst{gtg{\isacharunderscore}{\kern0pt}cUniv{\isadigit{0}}}\ \isactrlbold {\isasymand}\ \isaconst{gtg{\isacharunderscore}{\kern0pt}rz}\ {\isadigit{0}}\ {\isacharparenleft}{\kern0pt}\isaconst{gtg{\isacharunderscore}{\kern0pt}cT}\ \isavar{k}{\isacharparenright}{\kern0pt}\ \isactrlbold {\isasymand}\ \isaconst{gtg{\isacharunderscore}{\kern0pt}rz}\ {\isadigit{0}}\ \isavar{ax}{\isacharparenright}{\kern0pt}{\isacharparenright}{\kern0pt}}%
}%
\SNIP{Hybrids-Paper-Statements:thm:gtg-ent-top-models-c-0}{%
\isakeywordONE{thm}\isamarkupfalse%
\ gtg{\isacharunderscore}{\kern0pt}ent{\isacharunderscore}{\kern0pt}top{\isacharunderscore}{\kern0pt}models{\isacharunderscore}{\kern0pt}c%
\isanewline%
}%
\SNIP{Hybrids-Paper-Statements:thm:gtg-ent-top-models-c-1}{%
\isa{\isaconst{gtg{\isacharunderscore}{\kern0pt}zfcax}\ \isavar{ax}\ {\isasymLongrightarrow}\ \isaconst{gtg{\isacharunderscore}{\kern0pt}ent}\ \isavar{gp}\ {\isacharparenleft}{\kern0pt}\isaconst{TwN}\ {\isacharparenleft}{\kern0pt}\isaconst{Suc}\ {\isacharparenleft}{\kern0pt}\isaconst{Suc}\ \isavar{k}{\isacharparenright}{\kern0pt}{\isacharparenright}{\kern0pt}{\isacharparenright}{\kern0pt}\ \isavar{{\isasymGamma}}\ {\isacharparenleft}{\kern0pt}\isaconst{gset{\isacharunderscore}{\kern0pt}ops{\isachardot}{\kern0pt}gz{\isacharunderscore}{\kern0pt}tr}\ \isaconst{gzEq}\ \isaconst{gzMem}\ \isaconst{gzAll}\ {\isacharparenleft}{\kern0pt}\isaconst{gtg{\isacharunderscore}{\kern0pt}cRM}\ \isavar{k}\ \isavar{ax}{\isacharparenright}{\kern0pt}{\isacharparenright}{\kern0pt}}%
}%
\SNIP{Hybrids-Paper-Statements:thm:gtg-ent-univ-models-c-0}{%
\isakeywordONE{thm}\isamarkupfalse%
\ gtg{\isacharunderscore}{\kern0pt}ent{\isacharunderscore}{\kern0pt}univ{\isacharunderscore}{\kern0pt}models{\isacharunderscore}{\kern0pt}c%
\isanewline%
}%
\SNIP{Hybrids-Paper-Statements:thm:gtg-ent-univ-models-c-1}{%
\isa{\isaconst{gtg{\isacharunderscore}{\kern0pt}zfcax}\ \isavar{ax}\ {\isasymLongrightarrow}\ \isaconst{gtg{\isacharunderscore}{\kern0pt}ent}\ \isavar{gp}\ {\isacharparenleft}{\kern0pt}\isaconst{TwN}\ {\isacharparenleft}{\kern0pt}\isaconst{Suc}\ {\isadigit{0}}{\isacharparenright}{\kern0pt}{\isacharparenright}{\kern0pt}\ \isavar{{\isasymGamma}}\ {\isacharparenleft}{\kern0pt}\isaconst{gset{\isacharunderscore}{\kern0pt}ops{\isachardot}{\kern0pt}gz{\isacharunderscore}{\kern0pt}tr}\ \isaconst{gzEq}\ \isaconst{gzMem}\ \isaconst{gzAll}\ {\isacharparenleft}{\kern0pt}\isaconst{gtg{\isacharunderscore}{\kern0pt}cRM{\isadigit{1}}}\ \isavar{ax}{\isacharparenright}{\kern0pt}{\isacharparenright}{\kern0pt}}%
}%
\SNIP{Hybrids-Paper-Statements:thm:gtg-ConZFC-T-0}{%
\isakeywordONE{thm}\isamarkupfalse%
\ gtg{\isacharunderscore}{\kern0pt}ConZFC{\isacharunderscore}{\kern0pt}T%
\isanewline%
}%
\SNIP{Hybrids-Paper-Statements:thm:gtg-ConZFC-T-1}{%
\isa{{\isasymlbrakk}\isaconst{PNind}\ {\isasymin}\ \isavar{gp}{\isacharsemicolon}{\kern0pt}\ \isaconst{PSati}\ {\isasymin}\ \isavar{gp}{\isasymrbrakk}\ {\isasymLongrightarrow}\ \isaconst{gtg{\isacharunderscore}{\kern0pt}ent}\ \isavar{gp}\ {\isacharparenleft}{\kern0pt}\isaconst{TwN}\ {\isacharparenleft}{\kern0pt}\isaconst{Suc}\ \isavar{k}{\isacharparenright}{\kern0pt}{\isacharparenright}{\kern0pt}\ {\isasymemptyset}\ {\isacharparenleft}{\kern0pt}\isaconst{rga{\isachardot}{\kern0pt}ConOf}\ {\isacharparenleft}{\kern0pt}\isaconst{rga{\isachardot}{\kern0pt}iChkD}\ {\isacharparenleft}{\kern0pt}\isaconst{rga{\isachardot}{\kern0pt}drvChkIdxG}\ {\isacharparenleft}{\kern0pt}\isaconst{rga{\isachardot}{\kern0pt}gtgc{\isacharunderscore}{\kern0pt}tbl}\ {\isacharbrackleft}{\kern0pt}\isaconst{gtg{\isacharunderscore}{\kern0pt}cT}\ \isavar{k}{\isacharbrackright}{\kern0pt}{\isacharparenright}{\kern0pt}{\isacharparenright}{\kern0pt}{\isacharparenright}{\kern0pt}\ \isaconst{rga{\isachardot}{\kern0pt}cz{\isacharunderscore}{\kern0pt}badE}{\isacharparenright}{\kern0pt}}%
}%
\SNIP{Hybrids-Paper-Statements:thm:gtg-ConZFC-T-le-0}{%
\isakeywordONE{thm}\isamarkupfalse%
\ gtg{\isacharunderscore}{\kern0pt}ConZFC{\isacharunderscore}{\kern0pt}T{\isacharunderscore}{\kern0pt}le%
\isanewline%
}%
\SNIP{Hybrids-Paper-Statements:thm:gtg-ConZFC-T-le-1}{%
\isa{{\isasymlbrakk}\isaconst{PNind}\ {\isasymin}\ \isavar{gp}{\isacharsemicolon}{\kern0pt}\ \isaconst{PSati}\ {\isasymin}\ \isavar{gp}{\isacharsemicolon}{\kern0pt}\ \isaconst{gtg{\isacharunderscore}{\kern0pt}le}\ {\isacharparenleft}{\kern0pt}\isaconst{TwN}\ {\isacharparenleft}{\kern0pt}\isaconst{Suc}\ \isavar{k}{\isacharparenright}{\kern0pt}{\isacharparenright}{\kern0pt}\ \isavar{lv}{\isasymrbrakk}\ {\isasymLongrightarrow}\ \isaconst{gtg{\isacharunderscore}{\kern0pt}ent}\ \isavar{gp}\ \isavar{lv}\ {\isasymemptyset}\ {\isacharparenleft}{\kern0pt}\isaconst{rga{\isachardot}{\kern0pt}ConOf}\ {\isacharparenleft}{\kern0pt}\isaconst{rga{\isachardot}{\kern0pt}iChkD}\ {\isacharparenleft}{\kern0pt}\isaconst{rga{\isachardot}{\kern0pt}drvChkIdxG}\ {\isacharparenleft}{\kern0pt}\isaconst{rga{\isachardot}{\kern0pt}gtgc{\isacharunderscore}{\kern0pt}tbl}\ {\isacharbrackleft}{\kern0pt}\isaconst{gtg{\isacharunderscore}{\kern0pt}cT}\ \isavar{k}{\isacharbrackright}{\kern0pt}{\isacharparenright}{\kern0pt}{\isacharparenright}{\kern0pt}{\isacharparenright}{\kern0pt}\ \isaconst{rga{\isachardot}{\kern0pt}cz{\isacharunderscore}{\kern0pt}badE}{\isacharparenright}{\kern0pt}}%
}%
\SNIP{Hybrids-Paper-Statements:thm:gtg-ConZFC-A-0}{%
\isakeywordONE{thm}\isamarkupfalse%
\ gtg{\isacharunderscore}{\kern0pt}ConZFC{\isacharunderscore}{\kern0pt}A%
\isanewline%
}%
\SNIP{Hybrids-Paper-Statements:thm:gtg-ConZFC-A-1}{%
\isa{{\isasymlbrakk}\isaconst{PNind}\ {\isasymin}\ \isavar{gp}{\isacharsemicolon}{\kern0pt}\ \isaconst{PSati}\ {\isasymin}\ \isavar{gp}{\isasymrbrakk}\ {\isasymLongrightarrow}\ \isaconst{gtg{\isacharunderscore}{\kern0pt}ent}\ \isavar{gp}\ \isaconst{TwA}\ {\isasymemptyset}\ {\isacharparenleft}{\kern0pt}\isaconst{rga{\isachardot}{\kern0pt}ConOf}\ {\isacharparenleft}{\kern0pt}\isaconst{rga{\isachardot}{\kern0pt}iChkD}\ {\isacharparenleft}{\kern0pt}\isaconst{rga{\isachardot}{\kern0pt}drvChkIdxG}\ {\isacharparenleft}{\kern0pt}\isaconst{rga{\isachardot}{\kern0pt}gtgc{\isacharunderscore}{\kern0pt}tbl}\ {\isacharbrackleft}{\kern0pt}\isaconst{gtg{\isacharunderscore}{\kern0pt}cAxA}{\isacharbrackright}{\kern0pt}{\isacharparenright}{\kern0pt}{\isacharparenright}{\kern0pt}{\isacharparenright}{\kern0pt}\ \isaconst{rga{\isachardot}{\kern0pt}cz{\isacharunderscore}{\kern0pt}badE}{\isacharparenright}{\kern0pt}}%
}%
\SNIP{Hybrids-Paper-Statements:thm:gtg-ConZFC-T-nonvac-0}{%
\isakeywordONE{thm}\isamarkupfalse%
\ gtg{\isacharunderscore}{\kern0pt}ConZFC{\isacharunderscore}{\kern0pt}T{\isacharunderscore}{\kern0pt}nonvac%
\isanewline%
}%
\SNIP{Hybrids-Paper-Statements:thm:gtg-ConZFC-T-nonvac-1}{%
\isa{{\isasymlbrakk}\isaconst{PNind}\ {\isasymin}\ \isavar{gp}{\isacharsemicolon}{\kern0pt}\ \isaconst{PSati}\ {\isasymin}\ \isavar{gp}{\isacharsemicolon}{\kern0pt}\ \isaconst{prf{\isacharunderscore}{\kern0pt}derives{\isachardot}{\kern0pt}valid}\ {\isacharparenleft}{\kern0pt}\isaconst{rga{\isachardot}{\kern0pt}cz{\isacharunderscore}{\kern0pt}DR}\ {\isacharparenleft}{\kern0pt}\isaconst{rga{\isachardot}{\kern0pt}gtgc{\isacharunderscore}{\kern0pt}rel}\ {\isacharbrackleft}{\kern0pt}\isaconst{gtg{\isacharunderscore}{\kern0pt}cT}\ \isavar{k}{\isacharbrackright}{\kern0pt}{\isacharparenright}{\kern0pt}{\isacharparenright}{\kern0pt}\ \isavar{Q}{\isacharsemicolon}{\kern0pt}\ \isavar{Q}\ {\isasymC}{\isasymlbrakk}{\isacharbraceleft}{\kern0pt}{\isacharbar}{\kern0pt}{\isacharbar}{\kern0pt}{\isacharbraceright}{\kern0pt}\ {\isasymturnstile}\ \isactrlbold {\isasymnot}\isactrlbold v\isactrlsub {\isadigit{0}}\ \isactrlbold {\isacharequal}{\kern0pt}\ \isactrlbold v\isactrlsub {\isadigit{0}}{\isasymrbrakk}{\isasymrbrakk}\ {\isasymLongrightarrow}\ \isaconst{gtg{\isacharunderscore}{\kern0pt}ent}\ \isavar{gp}\ {\isacharparenleft}{\kern0pt}\isaconst{TwN}\ {\isacharparenleft}{\kern0pt}\isaconst{Suc}\ \isavar{k}{\isacharparenright}{\kern0pt}{\isacharparenright}{\kern0pt}\ {\isacharbraceleft}{\kern0pt}{\isacharbar}{\kern0pt}{\isacharbar}{\kern0pt}{\isacharbraceright}{\kern0pt}\ {\isacharparenleft}{\kern0pt}\isactrlbold {\isadigit{0}}\ \isactrlbold {\isacharequal}{\kern0pt}\ \isactrlbold {\isadigit{1}}{\isacharparenright}{\kern0pt}}%
}%
\SNIP{Hybrids-Paper-Statements:thm:gtg-ConZFC-A-nonvac-0}{%
\isakeywordONE{thm}\isamarkupfalse%
\ gtg{\isacharunderscore}{\kern0pt}ConZFC{\isacharunderscore}{\kern0pt}A{\isacharunderscore}{\kern0pt}nonvac%
\isanewline%
}%
\SNIP{Hybrids-Paper-Statements:thm:gtg-ConZFC-A-nonvac-1}{%
\isa{{\isasymlbrakk}\isaconst{PNind}\ {\isasymin}\ \isavar{gp}{\isacharsemicolon}{\kern0pt}\ \isaconst{PSati}\ {\isasymin}\ \isavar{gp}{\isacharsemicolon}{\kern0pt}\ \isaconst{prf{\isacharunderscore}{\kern0pt}derives{\isachardot}{\kern0pt}valid}\ {\isacharparenleft}{\kern0pt}\isaconst{rga{\isachardot}{\kern0pt}cz{\isacharunderscore}{\kern0pt}DR}\ {\isacharparenleft}{\kern0pt}\isaconst{rga{\isachardot}{\kern0pt}gtgc{\isacharunderscore}{\kern0pt}rel}\ {\isacharbrackleft}{\kern0pt}\isaconst{gtg{\isacharunderscore}{\kern0pt}cAxA}{\isacharbrackright}{\kern0pt}{\isacharparenright}{\kern0pt}{\isacharparenright}{\kern0pt}\ \isavar{Q}{\isacharsemicolon}{\kern0pt}\ \isavar{Q}\ {\isasymC}{\isasymlbrakk}{\isacharbraceleft}{\kern0pt}{\isacharbar}{\kern0pt}{\isacharbar}{\kern0pt}{\isacharbraceright}{\kern0pt}\ {\isasymturnstile}\ \isactrlbold {\isasymnot}\isactrlbold v\isactrlsub {\isadigit{0}}\ \isactrlbold {\isacharequal}{\kern0pt}\ \isactrlbold v\isactrlsub {\isadigit{0}}{\isasymrbrakk}{\isasymrbrakk}\ {\isasymLongrightarrow}\ \isaconst{gtg{\isacharunderscore}{\kern0pt}ent}\ \isavar{gp}\ \isaconst{TwA}\ {\isacharbraceleft}{\kern0pt}{\isacharbar}{\kern0pt}{\isacharbar}{\kern0pt}{\isacharbraceright}{\kern0pt}\ {\isacharparenleft}{\kern0pt}\isactrlbold {\isadigit{0}}\ \isactrlbold {\isacharequal}{\kern0pt}\ \isactrlbold {\isadigit{1}}{\isacharparenright}{\kern0pt}}%
}%
\SNIP{Hybrids-Paper-Statements:thm:gmt-gtg-reduce-0}{%
\isakeywordONE{thm}\isamarkupfalse%
\ gmt{\isacharunderscore}{\kern0pt}gtg{\isacharunderscore}{\kern0pt}reduce%
\isanewline%
}%
\SNIP{Hybrids-Paper-Statements:thm:gmt-gtg-reduce-1}{%
\isa{\isaconst{gmt{\isacharunderscore}{\kern0pt}der}\ {\isacharparenleft}{\kern0pt}\isaconst{enat}\ \isavar{n}{\isacharparenright}{\kern0pt}\ {\isacharparenleft}{\kern0pt}\isaconst{gmtJEl}\ {\isacharbrackleft}{\kern0pt}{\isacharbrackright}{\kern0pt}\ \isavar{c}\ {\isacharparenleft}{\kern0pt}\isaconst{gmtFin}\ {\isadigit{0}}{\isacharparenright}{\kern0pt}{\isacharparenright}{\kern0pt}\ {\isasymLongrightarrow}\ \isaconst{gtg{\isacharunderscore}{\kern0pt}ent}\ {\isacharbraceleft}{\kern0pt}\isaconst{PInf}{\isacharbraceright}{\kern0pt}\ {\isacharparenleft}{\kern0pt}\isaconst{TwN}\ \isavar{n}{\isacharparenright}{\kern0pt}\ {\isacharbraceleft}{\kern0pt}{\isacharbar}{\kern0pt}{\isacharbar}{\kern0pt}{\isacharbraceright}{\kern0pt}\ {\isacharparenleft}{\kern0pt}\isactrlbold {\isadigit{0}}\ \isactrlbold {\isacharequal}{\kern0pt}\ \isactrlbold {\isadigit{1}}{\isacharparenright}{\kern0pt}\isasep\isanewline%
}%
\SNIP{Hybrids-Paper-Statements:thm:gmt-gtg-reduce-2}{%
\isaconst{gmt{\isacharunderscore}{\kern0pt}der}\ {\isacharparenleft}{\kern0pt}\isaconst{enat}\ \isavar{n}{\isacharparenright}{\kern0pt}\ {\isacharparenleft}{\kern0pt}\isaconst{gmtJElEq}\ {\isacharbrackleft}{\kern0pt}{\isacharbrackright}{\kern0pt}\ \isaconst{gmtZero}\ {\isacharparenleft}{\kern0pt}\isaconst{gmtSuc}\ \isaconst{gmtZero}{\isacharparenright}{\kern0pt}\ \isaconst{gmtNat}{\isacharparenright}{\kern0pt}\ {\isasymLongrightarrow}\ \isaconst{gtg{\isacharunderscore}{\kern0pt}ent}\ {\isacharbraceleft}{\kern0pt}\isaconst{PInf}{\isacharbraceright}{\kern0pt}\ {\isacharparenleft}{\kern0pt}\isaconst{TwN}\ \isavar{n}{\isacharparenright}{\kern0pt}\ {\isacharbraceleft}{\kern0pt}{\isacharbar}{\kern0pt}{\isacharbar}{\kern0pt}{\isacharbraceright}{\kern0pt}\ {\isacharparenleft}{\kern0pt}\isactrlbold {\isadigit{0}}\ \isactrlbold {\isacharequal}{\kern0pt}\ \isactrlbold {\isadigit{1}}{\isacharparenright}{\kern0pt}}%
}%
\SNIP{Hybrids-Paper-Statements:thm:gmt-gtg-reduce-fin-0}{%
\isakeywordONE{thm}\isamarkupfalse%
\ gmt{\isacharunderscore}{\kern0pt}gtg{\isacharunderscore}{\kern0pt}reduce{\isacharunderscore}{\kern0pt}fin%
\isanewline%
}%
\SNIP{Hybrids-Paper-Statements:thm:gmt-gtg-reduce-fin-1}{%
\isa{\isaconst{gmt{\isacharunderscore}{\kern0pt}der{\isacharunderscore}{\kern0pt}fin}\ {\isacharparenleft}{\kern0pt}\isaconst{enat}\ \isavar{n}{\isacharparenright}{\kern0pt}\ {\isacharparenleft}{\kern0pt}\isaconst{gmtJEl}\ {\isacharbrackleft}{\kern0pt}{\isacharbrackright}{\kern0pt}\ \isavar{c}\ {\isacharparenleft}{\kern0pt}\isaconst{gmtFin}\ {\isadigit{0}}{\isacharparenright}{\kern0pt}{\isacharparenright}{\kern0pt}\ {\isasymLongrightarrow}\ \isaconst{gtg{\isacharunderscore}{\kern0pt}ent}\ {\isacharbraceleft}{\kern0pt}{\isacharbraceright}{\kern0pt}\ {\isacharparenleft}{\kern0pt}\isaconst{TwN}\ \isavar{n}{\isacharparenright}{\kern0pt}\ {\isacharbraceleft}{\kern0pt}{\isacharbar}{\kern0pt}{\isacharbar}{\kern0pt}{\isacharbraceright}{\kern0pt}\ {\isacharparenleft}{\kern0pt}\isactrlbold {\isadigit{0}}\ \isactrlbold {\isacharequal}{\kern0pt}\ \isactrlbold {\isadigit{1}}{\isacharparenright}{\kern0pt}}%
}%
\SNIP{Hybrids-Paper-Statements:thm:gmt-gtg-self-0}{%
\isakeywordONE{thm}\isamarkupfalse%
\ gmt{\isacharunderscore}{\kern0pt}gtg{\isacharunderscore}{\kern0pt}self%
\isanewline%
}%
\SNIP{Hybrids-Paper-Statements:thm:gmt-gtg-self-1}{%
\isa{\isaconst{gmt{\isacharunderscore}{\kern0pt}der}\ {\isacharparenleft}{\kern0pt}\isaconst{enat}\ \isavar{n}{\isacharparenright}{\kern0pt}\ {\isacharparenleft}{\kern0pt}\isaconst{gmtJEl}\ {\isacharbrackleft}{\kern0pt}{\isacharbrackright}{\kern0pt}\ {\isacharparenleft}{\kern0pt}\isaconst{gmtCU}\ \isavar{l}{\isacharparenright}{\kern0pt}\ {\isacharparenleft}{\kern0pt}\isaconst{gmtU}\ \isavar{l}{\isacharparenright}{\kern0pt}{\isacharparenright}{\kern0pt}\ {\isasymLongrightarrow}\ \isaconst{gtg{\isacharunderscore}{\kern0pt}ent}\ {\isacharbraceleft}{\kern0pt}\isaconst{PInf}{\isacharbraceright}{\kern0pt}\ {\isacharparenleft}{\kern0pt}\isaconst{TwN}\ \isavar{n}{\isacharparenright}{\kern0pt}\ {\isacharbraceleft}{\kern0pt}{\isacharbar}{\kern0pt}{\isacharbar}{\kern0pt}{\isacharbraceright}{\kern0pt}\ {\isacharparenleft}{\kern0pt}\isaconst{gset{\isacharunderscore}{\kern0pt}ops{\isachardot}{\kern0pt}sEx}\ \isaconst{gzAll}\ {\isacharparenleft}{\kern0pt}\isactrlbold {\isasymlambda}\isaconst{gzMem}\ \isactrlbold v\isactrlsub {\isadigit{0}}\ \isactrlbold v\isactrlsub {\isadigit{0}}{\isacharparenright}{\kern0pt}{\isacharparenright}{\kern0pt}}%
}%
\SNIP{Hybrids-Paper-Statements:context:rga-0}{%
\isakeywordONE{context}\isamarkupfalse%
\ rga%
}%
\SNIP{Hybrids-Paper-Statements:thm:gzf-ent-iff-entails-0}{%
\isakeywordONE{thm}\isamarkupfalse%
\ gzf{\isacharunderscore}{\kern0pt}ent{\isacharunderscore}{\kern0pt}iff{\isacharunderscore}{\kern0pt}entails%
\isanewline%
}%
\SNIP{Hybrids-Paper-Statements:thm:gzf-ent-iff-entails-1}{%
\isa{\isaconst{gzf{\isacharunderscore}{\kern0pt}ent}\ \isavar{gp}\ \isavar{{\isasymGamma}}\ \isavar{c}\ {\isacharequal}{\kern0pt}\ \isaconst{prf{\isacharunderscore}{\kern0pt}derives{\isachardot}{\kern0pt}entails}\ {\isacharparenleft}{\kern0pt}\isaconst{gzf{\isacharunderscore}{\kern0pt}derives}\ \isavar{gp}{\isacharparenright}{\kern0pt}\ \isavar{{\isasymGamma}}\ \isavar{c}}%
}%
\SNIP{Hybrids-Paper-Statements:thm:gxh-zf-consistency-0}{%
\isakeywordONE{thm}\isamarkupfalse%
\ gxh{\isacharunderscore}{\kern0pt}zf{\isacharunderscore}{\kern0pt}consistency%
\isanewline%
}%
\SNIP{Hybrids-Paper-Statements:thm:gxh-zf-consistency-1}{%
\isa{{\isasymlbrakk}\isaconst{PSati}\ {\isasymin}\ \isavar{gp}{\isacharsemicolon}{\kern0pt}\ \isaconst{PInf}\ {\isasymin}\ \isavar{gp}{\isacharsemicolon}{\kern0pt}\ {\isasymnexists}\isabound{Q}{\isachardot}{\kern0pt}\ \isaconst{prf{\isacharunderscore}{\kern0pt}derives{\isachardot}{\kern0pt}proves}\ {\isacharparenleft}{\kern0pt}\isaconst{gzf{\isacharunderscore}{\kern0pt}derives}\ \isavar{gp}{\isacharparenright}{\kern0pt}\ \isabound{Q}\ {\isacharbraceleft}{\kern0pt}{\isacharbar}{\kern0pt}{\isacharbar}{\kern0pt}{\isacharbraceright}{\kern0pt}\ {\isacharparenleft}{\kern0pt}\isactrlbold {\isadigit{0}}\ \isactrlbold {\isacharequal}{\kern0pt}\ \isactrlbold {\isadigit{1}}{\isacharparenright}{\kern0pt}{\isasymrbrakk}\ {\isasymLongrightarrow}\ {\isasymnot}\ \isaconst{gxh{\isacharunderscore}{\kern0pt}incons}\ {\isacharparenleft}{\kern0pt}\isaconst{zf{\isacharunderscore}{\kern0pt}syntax{\isachardot}{\kern0pt}zf{\isacharunderscore}{\kern0pt}axiom}\ {\isasymlbrace}\isaconst{roNot}{\isasymrbrace}\ {\isasymlbrace}\isaconst{roOr}{\isasymrbrace}\ {\isasymlbrace}\isaconst{roEq}{\isasymrbrace}\ {\isadigit{1}}{\isadigit{0}}\ {\isadigit{1}}{\isadigit{1}}\ \isavar{wac}{\isacharparenright}{\kern0pt}\ {\isacharbraceleft}{\kern0pt}{\isacharbraceright}{\kern0pt}\ \isavar{ar}}%
}%
\SNIP{Hybrids-Paper-Statements:thm:cz-chkS-complete-0}{%
\isakeywordONE{thm}\isamarkupfalse%
\ cz{\isacharunderscore}{\kern0pt}chkS{\isacharunderscore}{\kern0pt}complete%
\isanewline%
}%
\SNIP{Hybrids-Paper-Statements:thm:cz-chkS-complete-1}{%
\isa{{\isasymlbrakk}\isaconst{prf{\isacharunderscore}{\kern0pt}derives{\isachardot}{\kern0pt}valid}\ {\isacharparenleft}{\kern0pt}\isaconst{zf{\isacharunderscore}{\kern0pt}syntax{\isachardot}{\kern0pt}derives}\ {\isasymlbrace}\isaconst{roNot}{\isasymrbrace}\ {\isasymlbrace}\isaconst{roOr}{\isasymrbrace}\ {\isasymlbrace}\isaconst{roEq}{\isasymrbrace}\ {\isadigit{1}}{\isadigit{0}}\ {\isadigit{1}}{\isadigit{1}}\ \isavar{wac}{\isacharparenright}{\kern0pt}\ \isavar{P}{\isacharsemicolon}{\kern0pt}\ \isaconst{zf{\isacharunderscore}{\kern0pt}syntax{\isachardot}{\kern0pt}zz{\isacharunderscore}{\kern0pt}zwf{\isacharunderscore}{\kern0pt}prf}\ {\isasymlbrace}\isaconst{roNot}{\isasymrbrace}\ {\isasymlbrace}\isaconst{roOr}{\isasymrbrace}\ {\isasymlbrace}\isaconst{roEq}{\isasymrbrace}\ {\isadigit{1}}{\isadigit{0}}\ {\isadigit{1}}{\isadigit{1}}\ \isavar{P}{\isacharsemicolon}{\kern0pt}\ \isavar{P}\ {\isasymC}{\isasymlbrakk}{\isacharbraceleft}{\kern0pt}{\isacharbar}{\kern0pt}{\isacharbar}{\kern0pt}{\isacharbraceright}{\kern0pt}\ {\isasymturnstile}\ \isavar{c}{\isasymrbrakk}{\isasymrbrakk}\ {\isasymLongrightarrow}\ {\isasymexists}\isabound{L}{\isachardot}{\kern0pt}\ {\isasymemptyset}\ {\isasymturnstile}\ \isaconst{iChkD}\ {\isacharparenleft}{\kern0pt}\isaconst{drvChkIdxG}\ {\isacharparenleft}{\kern0pt}\isaconst{cz{\isacharunderscore}{\kern0pt}tblS}\ \isavar{wac}{\isacharparenright}{\kern0pt}{\isacharparenright}{\kern0pt}\ {\isacharparenleft}{\kern0pt}\isactrlbold n\isabound{L}{\isacharparenright}{\kern0pt}\ {\isacharparenleft}{\kern0pt}\isactrlbold n{\isasymlbrace}\isavar{c}{\isasymrbrace}{\isacharparenright}{\kern0pt}}%
}%
\SNIP{Hybrids-Paper-Statements:thm:cz-tblS-accept-iff-0}{%
\isakeywordONE{thm}\isamarkupfalse%
\ cz{\isacharunderscore}{\kern0pt}tblS{\isacharunderscore}{\kern0pt}accept{\isacharunderscore}{\kern0pt}iff%
\isanewline%
}%
\SNIP{Hybrids-Paper-Statements:thm:cz-tblS-accept-iff-1}{%
\isa{\isaconst{zf{\isacharunderscore}{\kern0pt}syntax{\isachardot}{\kern0pt}zz{\isacharunderscore}{\kern0pt}zwf}\ {\isasymlbrace}\isaconst{roNot}{\isasymrbrace}\ {\isasymlbrace}\isaconst{roOr}{\isasymrbrace}\ {\isasymlbrace}\isaconst{roEq}{\isasymrbrace}\ {\isadigit{1}}{\isadigit{0}}\ {\isadigit{1}}{\isadigit{1}}\ \isavar{c}\ {\isasymLongrightarrow}\ {\isacharparenleft}{\kern0pt}{\isasymexists}\isabound{L}{\isachardot}{\kern0pt}\ {\isasymemptyset}\ {\isasymturnstile}\ \isaconst{iChkD}\ {\isacharparenleft}{\kern0pt}\isaconst{drvChkIdxG}\ {\isacharparenleft}{\kern0pt}\isaconst{cz{\isacharunderscore}{\kern0pt}tblS}\ \isavar{wac}{\isacharparenright}{\kern0pt}{\isacharparenright}{\kern0pt}\ {\isacharparenleft}{\kern0pt}\isactrlbold n\isabound{L}{\isacharparenright}{\kern0pt}\ {\isacharparenleft}{\kern0pt}\isactrlbold n{\isasymlbrace}\isavar{c}{\isasymrbrace}{\isacharparenright}{\kern0pt}{\isacharparenright}{\kern0pt}\ {\isacharequal}{\kern0pt}\ \isaconst{gzthm}\ \isavar{wac}\ {\isacharbraceleft}{\kern0pt}{\isacharbar}{\kern0pt}{\isacharbar}{\kern0pt}{\isacharbraceright}{\kern0pt}\ \isavar{c}}%
}%
\SNIP{Hybrids-Paper-Statements:thm:cz-tblZFCS-accept-iff-0}{%
\isakeywordONE{thm}\isamarkupfalse%
\ cz{\isacharunderscore}{\kern0pt}tblZFCS{\isacharunderscore}{\kern0pt}accept{\isacharunderscore}{\kern0pt}iff%
\isanewline%
}%
\SNIP{Hybrids-Paper-Statements:thm:cz-tblZFCS-accept-iff-1}{%
\isa{{\isacharparenleft}{\kern0pt}{\isasymexists}\isabound{L}{\isachardot}{\kern0pt}\ {\isasymemptyset}\ {\isasymturnstile}\ \isaconst{iChkD}\ {\isacharparenleft}{\kern0pt}\isaconst{drvChkIdxG}\ \isaconst{cz{\isacharunderscore}{\kern0pt}tblZFCS}{\isacharparenright}{\kern0pt}\ {\isacharparenleft}{\kern0pt}\isactrlbold n\isabound{L}{\isacharparenright}{\kern0pt}\ \isaconst{cz{\isacharunderscore}{\kern0pt}badE}{\isacharparenright}{\kern0pt}\ {\isacharequal}{\kern0pt}\ \isaconst{gzthm}\ \isaconst{True}\ {\isacharbraceleft}{\kern0pt}{\isacharbar}{\kern0pt}{\isacharbar}{\kern0pt}{\isacharbraceright}{\kern0pt}\ {\isacharparenleft}{\kern0pt}\isactrlbold {\isasymnot}\isactrlbold v\isactrlsub {\isadigit{0}}\ \isactrlbold {\isacharequal}{\kern0pt}\ \isactrlbold v\isactrlsub {\isadigit{0}}{\isacharparenright}{\kern0pt}}%
}%
\SNIP{Hybrids-Paper-Statements:thm:cz-tblZFCS-true-iff-0}{%
\isakeywordONE{thm}\isamarkupfalse%
\ cz{\isacharunderscore}{\kern0pt}tblZFCS{\isacharunderscore}{\kern0pt}true{\isacharunderscore}{\kern0pt}iff%
\isanewline%
}%
\SNIP{Hybrids-Paper-Statements:thm:cz-tblZFCS-true-iff-1}{%
\isa{\isaconst{omv}\ {\isacharparenleft}{\kern0pt}\isaconst{ConOf}\ {\isacharparenleft}{\kern0pt}\isaconst{iChkD}\ {\isacharparenleft}{\kern0pt}\isaconst{drvChkIdxG}\ \isaconst{cz{\isacharunderscore}{\kern0pt}tblZFCS}{\isacharparenright}{\kern0pt}{\isacharparenright}{\kern0pt}\ \isaconst{cz{\isacharunderscore}{\kern0pt}badE}{\isacharparenright}{\kern0pt}\ {\isasymlbrace}\isaconst{True}{\isasymrbrace}\ {\isacharequal}{\kern0pt}\ {\isacharparenleft}{\kern0pt}{\isasymnot}\ \isaconst{gzthm}\ \isaconst{True}\ {\isacharbraceleft}{\kern0pt}{\isacharbar}{\kern0pt}{\isacharbar}{\kern0pt}{\isacharbraceright}{\kern0pt}\ {\isacharparenleft}{\kern0pt}\isactrlbold {\isasymnot}\isactrlbold v\isactrlsub {\isadigit{0}}\ \isactrlbold {\isacharequal}{\kern0pt}\ \isactrlbold v\isactrlsub {\isadigit{0}}{\isacharparenright}{\kern0pt}{\isacharparenright}{\kern0pt}}%
}%
\SNIP{Hybrids-Paper-Statements:thm:cz-ConOf-true-iffG-0}{%
\isakeywordONE{thm}\isamarkupfalse%
\ cz{\isacharunderscore}{\kern0pt}ConOf{\isacharunderscore}{\kern0pt}true{\isacharunderscore}{\kern0pt}iffG%
\isanewline%
}%
\SNIP{Hybrids-Paper-Statements:thm:cz-ConOf-true-iffG-1}{%
\isa{{\isasymlbrakk}\isaconst{Syntax{\isacharunderscore}{\kern0pt}Term{\isachardot}{\kern0pt}closed}\ \isavar{bad}{\isacharsemicolon}{\kern0pt}\ {\isasymemptyset}\ {\isasymturnstile}\ \isavar{bad}\ \isactrlbold N{\isasymrbrakk}\ {\isasymLongrightarrow}\ \isaconst{omv}\ {\isacharparenleft}{\kern0pt}\isaconst{ConOf}\ {\isacharparenleft}{\kern0pt}\isaconst{iChkD}\ \isavar{Dt}{\isacharparenright}{\kern0pt}\ \isavar{bad}{\isacharparenright}{\kern0pt}\ {\isasymlbrace}\isaconst{True}{\isasymrbrace}\ {\isacharequal}{\kern0pt}\ {\isacharparenleft}{\kern0pt}{\isasymforall}\isabound{L}{\isachardot}{\kern0pt}\ {\isasymnot}\ {\isasymemptyset}\ {\isasymturnstile}\ \isaconst{iChkD}\ \isavar{Dt}\ {\isacharparenleft}{\kern0pt}\isactrlbold n\isabound{L}{\isacharparenright}{\kern0pt}\ \isavar{bad}{\isacharparenright}{\kern0pt}}%
}%
\SNIP{Hybrids-Paper-Statements:thm:gmk-soundP-0}{%
\isakeywordONE{thm}\isamarkupfalse%
\ gmk{\isacharunderscore}{\kern0pt}soundP%
\isanewline%
}%
\SNIP{Hybrids-Paper-Statements:thm:gmk-soundP-1}{%
\isa{{\isasymlbrakk}\isaconst{gml{\isacharunderscore}{\kern0pt}derP}\ \isavar{J}{\isacharsemicolon}{\kern0pt}\ \isaconst{gmk{\isacharunderscore}{\kern0pt}vctx}\ {\isacharparenleft}{\kern0pt}\isaconst{gms{\isacharunderscore}{\kern0pt}gml{\isacharunderscore}{\kern0pt}ctx}\ \isavar{J}{\isacharparenright}{\kern0pt}{\isasymrbrakk}\ {\isasymLongrightarrow}\ \isaconst{gmkR{\isachardot}{\kern0pt}gmk{\isacharunderscore}{\kern0pt}holds}\ \isavar{J}}%
}%
\SNIP{Hybrids-Paper-Statements:thm:gmk-closed-El-0}{%
\isakeywordONE{thm}\isamarkupfalse%
\ gmk{\isacharunderscore}{\kern0pt}closed{\isacharunderscore}{\kern0pt}El%
\isanewline%
}%
\SNIP{Hybrids-Paper-Statements:thm:gmk-closed-El-1}{%
\isa{\isaconst{gml{\isacharunderscore}{\kern0pt}derP}\ {\isacharparenleft}{\kern0pt}\isaconst{JEl}\ {\isacharbrackleft}{\kern0pt}{\isacharbrackright}{\kern0pt}\ \isavar{c}\ \isavar{A}{\isacharparenright}{\kern0pt}\ {\isasymLongrightarrow}\ {\isasymemptyset}\ {\isasymturnstile}\ \isaconst{gmk{\isacharunderscore}{\kern0pt}per}\ {\isacharparenleft}{\kern0pt}\isaconst{gms{\isacharunderscore}{\kern0pt}erT}\ \isavar{A}{\isacharparenright}{\kern0pt}\ \isaconst{gmsV}\ {\isacharbrackleft}{\kern0pt}{\isacharbrackright}{\kern0pt}\ {\isacharparenleft}{\kern0pt}\isaconst{gmkC}\ {\isacharparenleft}{\kern0pt}\isaconst{gms{\isacharunderscore}{\kern0pt}erO}\ \isavar{c}{\isacharparenright}{\kern0pt}\ {\isacharbrackleft}{\kern0pt}{\isacharbrackright}{\kern0pt}{\isacharparenright}{\kern0pt}\ {\isacharparenleft}{\kern0pt}\isaconst{gmkC}\ {\isacharparenleft}{\kern0pt}\isaconst{gms{\isacharunderscore}{\kern0pt}erO}\ \isavar{c}{\isacharparenright}{\kern0pt}\ {\isacharbrackleft}{\kern0pt}{\isacharbrackright}{\kern0pt}{\isacharparenright}{\kern0pt}}%
}%
\SNIP{Hybrids-Paper-Statements:thm:gmk-total-N-0}{%
\isakeywordONE{thm}\isamarkupfalse%
\ gmk{\isacharunderscore}{\kern0pt}total{\isacharunderscore}{\kern0pt}N%
\isanewline%
}%
\SNIP{Hybrids-Paper-Statements:thm:gmk-total-N-1}{%
\isa{\isaconst{gml{\isacharunderscore}{\kern0pt}derP}\ {\isacharparenleft}{\kern0pt}\isaconst{JEl}\ {\isacharbrackleft}{\kern0pt}{\isacharbrackright}{\kern0pt}\ \isavar{c}\ \isaconst{gmlNat}{\isacharparenright}{\kern0pt}\ {\isasymLongrightarrow}\ {\isasymemptyset}\ {\isasymturnstile}\ \isaconst{dper}\ \isaconst{DN}\ {\isacharparenleft}{\kern0pt}\isaconst{gmkC}\ {\isacharparenleft}{\kern0pt}\isaconst{gms{\isacharunderscore}{\kern0pt}erO}\ \isavar{c}{\isacharparenright}{\kern0pt}\ {\isacharbrackleft}{\kern0pt}{\isacharbrackright}{\kern0pt}{\isacharparenright}{\kern0pt}\ {\isacharparenleft}{\kern0pt}\isaconst{gmkC}\ {\isacharparenleft}{\kern0pt}\isaconst{gms{\isacharunderscore}{\kern0pt}erO}\ \isavar{c}{\isacharparenright}{\kern0pt}\ {\isacharbrackleft}{\kern0pt}{\isacharbrackright}{\kern0pt}{\isacharparenright}{\kern0pt}}%
}%
\SNIP{Hybrids-Paper-Statements:thm:gmk-total-fun-0}{%
\isakeywordONE{thm}\isamarkupfalse%
\ gmk{\isacharunderscore}{\kern0pt}total{\isacharunderscore}{\kern0pt}fun%
\isanewline%
}%
\SNIP{Hybrids-Paper-Statements:thm:gmk-total-fun-1}{%
\isa{\isaconst{gml{\isacharunderscore}{\kern0pt}derP}\ {\isacharparenleft}{\kern0pt}\isaconst{JEl}\ {\isacharbrackleft}{\kern0pt}{\isacharbrackright}{\kern0pt}\ \isavar{f}\ \isaconst{gpg{\isacharunderscore}{\kern0pt}ctl{\isacharunderscore}{\kern0pt}PiNN}{\isacharparenright}{\kern0pt}\ {\isasymLongrightarrow}\ {\isasymemptyset}\ {\isasymturnstile}\ \isaconst{dper}\ \isaconst{DN}\ {\isacharparenleft}{\kern0pt}\isaconst{cmApp}\ {\isacharparenleft}{\kern0pt}\isaconst{gmkC}\ {\isacharparenleft}{\kern0pt}\isaconst{gms{\isacharunderscore}{\kern0pt}erO}\ \isavar{f}{\isacharparenright}{\kern0pt}\ {\isacharbrackleft}{\kern0pt}{\isacharbrackright}{\kern0pt}{\isacharparenright}{\kern0pt}\ {\isacharparenleft}{\kern0pt}\isaconst{cmNum}\ {\isacharparenleft}{\kern0pt}\isactrlbold n\isavar{m}{\isacharparenright}{\kern0pt}{\isacharparenright}{\kern0pt}{\isacharparenright}{\kern0pt}\ {\isacharparenleft}{\kern0pt}\isaconst{cmApp}\ {\isacharparenleft}{\kern0pt}\isaconst{gmkC}\ {\isacharparenleft}{\kern0pt}\isaconst{gms{\isacharunderscore}{\kern0pt}erO}\ \isavar{f}{\isacharparenright}{\kern0pt}\ {\isacharbrackleft}{\kern0pt}{\isacharbrackright}{\kern0pt}{\isacharparenright}{\kern0pt}\ {\isacharparenleft}{\kern0pt}\isaconst{cmNum}\ {\isacharparenleft}{\kern0pt}\isactrlbold n\isavar{m}{\isacharparenright}{\kern0pt}{\isacharparenright}{\kern0pt}{\isacharparenright}{\kern0pt}}%
}%
\SNIP{Hybrids-Paper-Statements:thm:gmk-codeval-N-0}{%
\isakeywordONE{thm}\isamarkupfalse%
\ gmk{\isacharunderscore}{\kern0pt}codeval{\isacharunderscore}{\kern0pt}N%
\isanewline%
}%
\SNIP{Hybrids-Paper-Statements:thm:gmk-codeval-N-1}{%
\isa{\isaconst{gml{\isacharunderscore}{\kern0pt}derP}\ {\isacharparenleft}{\kern0pt}\isaconst{JEl}\ {\isacharbrackleft}{\kern0pt}{\isacharbrackright}{\kern0pt}\ \isavar{c}\ \isaconst{gmlNat}{\isacharparenright}{\kern0pt}\ {\isasymLongrightarrow}\ {\isasymexists}{\isacharbang}{\kern0pt}\isabound{n}{\isachardot}{\kern0pt}\ {\isasymemptyset}\ {\isasymturnstile}\ \isaconst{cmVal}\ {\isacharparenleft}{\kern0pt}\isaconst{gmkC}\ {\isacharparenleft}{\kern0pt}\isaconst{gms{\isacharunderscore}{\kern0pt}erO}\ \isavar{c}{\isacharparenright}{\kern0pt}\ {\isacharbrackleft}{\kern0pt}{\isacharbrackright}{\kern0pt}{\isacharparenright}{\kern0pt}\ {\isacharparenleft}{\kern0pt}\isactrlbold n\isabound{n}{\isacharparenright}{\kern0pt}}%
}%
\SNIP{Hybrids-Paper-Statements:thm:gmk-codeval-fun-0}{%
\isakeywordONE{thm}\isamarkupfalse%
\ gmk{\isacharunderscore}{\kern0pt}codeval{\isacharunderscore}{\kern0pt}fun%
\isanewline%
}%
\SNIP{Hybrids-Paper-Statements:thm:gmk-codeval-fun-1}{%
\isa{\isaconst{gml{\isacharunderscore}{\kern0pt}derP}\ {\isacharparenleft}{\kern0pt}\isaconst{JEl}\ {\isacharbrackleft}{\kern0pt}{\isacharbrackright}{\kern0pt}\ \isavar{f}\ \isaconst{gpg{\isacharunderscore}{\kern0pt}ctl{\isacharunderscore}{\kern0pt}PiNN}{\isacharparenright}{\kern0pt}\ {\isasymLongrightarrow}\ {\isasymexists}{\isacharbang}{\kern0pt}\isabound{n}{\isachardot}{\kern0pt}\ {\isasymemptyset}\ {\isasymturnstile}\ \isaconst{cmVal}\ {\isacharparenleft}{\kern0pt}\isaconst{cmApp}\ {\isacharparenleft}{\kern0pt}\isaconst{gmkC}\ {\isacharparenleft}{\kern0pt}\isaconst{gms{\isacharunderscore}{\kern0pt}erO}\ \isavar{f}{\isacharparenright}{\kern0pt}\ {\isacharbrackleft}{\kern0pt}{\isacharbrackright}{\kern0pt}{\isacharparenright}{\kern0pt}\ {\isacharparenleft}{\kern0pt}\isaconst{cmNum}\ {\isacharparenleft}{\kern0pt}\isactrlbold n\isavar{m}{\isacharparenright}{\kern0pt}{\isacharparenright}{\kern0pt}{\isacharparenright}{\kern0pt}\ {\isacharparenleft}{\kern0pt}\isactrlbold n\isabound{n}{\isacharparenright}{\kern0pt}}%
}%
\SNIP{Hybrids-Paper-Statements:thm:gmk-consistent-0}{%
\isakeywordONE{thm}\isamarkupfalse%
\ gmk{\isacharunderscore}{\kern0pt}consistent%
\isanewline%
}%
\SNIP{Hybrids-Paper-Statements:thm:gmk-consistent-1}{%
\isa{{\isasymnot}\ \isaconst{gml{\isacharunderscore}{\kern0pt}derP}\ {\isacharparenleft}{\kern0pt}\isaconst{JEl}\ {\isacharbrackleft}{\kern0pt}{\isacharbrackright}{\kern0pt}\ \isavar{c}\ {\isacharparenleft}{\kern0pt}\isaconst{gmlFin}\ {\isadigit{0}}{\isacharparenright}{\kern0pt}{\isacharparenright}{\kern0pt}\isasep\isanewline%
}%
\SNIP{Hybrids-Paper-Statements:thm:gmk-consistent-2}{%
{\isasymnot}\ \isaconst{gml{\isacharunderscore}{\kern0pt}derP}\ {\isacharparenleft}{\kern0pt}\isaconst{JElEq}\ {\isacharbrackleft}{\kern0pt}{\isacharbrackright}{\kern0pt}\ \isaconst{gmlZero}\ {\isacharparenleft}{\kern0pt}\isaconst{gmlSuc}\ \isaconst{gmlZero}{\isacharparenright}{\kern0pt}\ \isaconst{gmlNat}{\isacharparenright}{\kern0pt}}%
}%
\SNIP{Hybrids-Paper-Statements:thm:gmk-smith-0}{%
\isakeywordONE{thm}\isamarkupfalse%
\ gmk{\isacharunderscore}{\kern0pt}smith%
\isanewline%
}%
\SNIP{Hybrids-Paper-Statements:thm:gmk-smith-1}{%
\isa{{\isasymlbrakk}\isaconst{gml{\isacharunderscore}{\kern0pt}derP}\ \isavar{J}{\isacharsemicolon}{\kern0pt}\ \isaconst{gmk{\isacharunderscore}{\kern0pt}vctx}\ {\isacharparenleft}{\kern0pt}\isaconst{gms{\isacharunderscore}{\kern0pt}gml{\isacharunderscore}{\kern0pt}ctx}\ \isavar{J}{\isacharparenright}{\kern0pt}{\isasymrbrakk}\ {\isasymLongrightarrow}\ \isaconst{gms{\isacharunderscore}{\kern0pt}gml{\isacharunderscore}{\kern0pt}erJ}\ \isaconst{gms{\isacharunderscore}{\kern0pt}sder{\isacharunderscore}{\kern0pt}noU}\ \isavar{J}}%
}%
\SNIP{Hybrids-Paper-Statements:thm:gpg-ctl-no-el-nonpos-0}{%
\isakeywordONE{thm}\isamarkupfalse%
\ gpg{\isacharunderscore}{\kern0pt}ctl{\isacharunderscore}{\kern0pt}no{\isacharunderscore}{\kern0pt}el{\isacharunderscore}{\kern0pt}nonpos%
\isanewline%
}%
\SNIP{Hybrids-Paper-Statements:thm:gpg-ctl-no-el-nonpos-1}{%
\isa{{\isasymnot}\ \isaconst{gml{\isacharunderscore}{\kern0pt}derP}\ {\isacharparenleft}{\kern0pt}\isaconst{JEl}\ {\isacharbrackleft}{\kern0pt}{\isacharbrackright}{\kern0pt}\ \isavar{f}\ \isaconst{gpg{\isacharunderscore}{\kern0pt}ctl{\isacharunderscore}{\kern0pt}PiF}{\isacharparenright}{\kern0pt}}%
}%
\SNIP{Hybrids-Paper-Statements:thm:gmk-total-fun-all-0}{%
\isakeywordONE{thm}\isamarkupfalse%
\ gmk{\isacharunderscore}{\kern0pt}total{\isacharunderscore}{\kern0pt}fun{\isacharunderscore}{\kern0pt}all%
\isanewline%
}%
\SNIP{Hybrids-Paper-Statements:thm:gmk-total-fun-all-1}{%
\isa{\isaconst{gml{\isacharunderscore}{\kern0pt}derP}\ {\isacharparenleft}{\kern0pt}\isaconst{JEl}\ {\isacharbrackleft}{\kern0pt}{\isacharbrackright}{\kern0pt}\ \isavar{f}\ \isaconst{gpg{\isacharunderscore}{\kern0pt}ctl{\isacharunderscore}{\kern0pt}PiNN}{\isacharparenright}{\kern0pt}\ {\isasymLongrightarrow}\ {\isasymemptyset}\ {\isasymturnstile}\ \isactrlbold A\ \isactrlbold {\isasymcdot}\ {\isacharparenleft}{\kern0pt}\isactrlbold {\isasymlambda}\isaconst{dper}\ \isaconst{DN}\ {\isacharparenleft}{\kern0pt}\isaconst{cmApp}\ {\isacharparenleft}{\kern0pt}\isaconst{gmkC}\ {\isacharparenleft}{\kern0pt}\isaconst{gms{\isacharunderscore}{\kern0pt}erO}\ \isavar{f}{\isacharparenright}{\kern0pt}\ {\isacharbrackleft}{\kern0pt}{\isacharbrackright}{\kern0pt}{\isacharparenright}{\kern0pt}\ {\isacharparenleft}{\kern0pt}\isaconst{cmNum}\ \isactrlbold v\isactrlsub {\isadigit{0}}{\isacharparenright}{\kern0pt}{\isacharparenright}{\kern0pt}\ {\isacharparenleft}{\kern0pt}\isaconst{cmApp}\ {\isacharparenleft}{\kern0pt}\isaconst{gmkC}\ {\isacharparenleft}{\kern0pt}\isaconst{gms{\isacharunderscore}{\kern0pt}erO}\ \isavar{f}{\isacharparenright}{\kern0pt}\ {\isacharbrackleft}{\kern0pt}{\isacharbrackright}{\kern0pt}{\isacharparenright}{\kern0pt}\ {\isacharparenleft}{\kern0pt}\isaconst{cmNum}\ \isactrlbold v\isactrlsub {\isadigit{0}}{\isacharparenright}{\kern0pt}{\isacharparenright}{\kern0pt}{\isacharparenright}{\kern0pt}}%
}%
\SNIP{Hybrids-Paper-Statements:thm:pgf-adr-gsem-sound-0}{%
\isakeywordONE{thm}\isamarkupfalse%
\ pgf{\isacharunderscore}{\kern0pt}adr{\isacharunderscore}{\kern0pt}gsem{\isacharunderscore}{\kern0pt}sound%
\isanewline%
}%
\SNIP{Hybrids-Paper-Statements:thm:pgf-adr-gsem-sound-1}{%
\isa{\isaconst{gsem{\isacharunderscore}{\kern0pt}sound}\ \isaconst{adr{\isacharunderscore}{\kern0pt}derives}\ \isaconst{adr{\isacharunderscore}{\kern0pt}step}}%
}%
\SNIP{Hybrids-Paper-Statements:thm:pgf-adi-gsem-sound-0}{%
\isakeywordONE{thm}\isamarkupfalse%
\ pgf{\isacharunderscore}{\kern0pt}adi{\isacharunderscore}{\kern0pt}gsem{\isacharunderscore}{\kern0pt}sound%
\isanewline%
}%
\SNIP{Hybrids-Paper-Statements:thm:pgf-adi-gsem-sound-1}{%
\isa{\isaconst{gsem{\isacharunderscore}{\kern0pt}sound}\ \isaconst{adi{\isacharunderscore}{\kern0pt}derives}\ {\isacharparenleft}{\kern0pt}{\isasymlambda}\isabound{P}\ \isabound{H}\ \isabound{c}{\isachardot}{\kern0pt}\ \isaconst{gfixStep}\ \isabound{P}\ \isabound{H}\ \isabound{c}\ {\isasymor}\ \isaconst{adi{\isacharunderscore}{\kern0pt}step}\ \isabound{P}\ \isabound{H}\ \isabound{c}{\isacharparenright}{\kern0pt}}%
}%
\SNIP{Hybrids-Paper-Statements:thm:pgf-adr-disj-prop-0}{%
\isakeywordONE{thm}\isamarkupfalse%
\ pgf{\isacharunderscore}{\kern0pt}adr{\isacharunderscore}{\kern0pt}disj{\isacharunderscore}{\kern0pt}prop%
\isanewline%
}%
\SNIP{Hybrids-Paper-Statements:thm:pgf-adr-disj-prop-1}{%
\isa{\isaconst{prf{\isacharunderscore}{\kern0pt}derives{\isachardot}{\kern0pt}entails}\ \isaconst{adr{\isacharunderscore}{\kern0pt}derives}\ {\isasymemptyset}\ {\isacharparenleft}{\kern0pt}\isavar{a}\ \isactrlbold {\isasymor}\ \isavar{b}{\isacharparenright}{\kern0pt}\ {\isasymLongrightarrow}\ \isaconst{prf{\isacharunderscore}{\kern0pt}derives{\isachardot}{\kern0pt}entails}\ \isaconst{adr{\isacharunderscore}{\kern0pt}derives}\ {\isasymemptyset}\ \isavar{a}\ {\isasymor}\ \isaconst{prf{\isacharunderscore}{\kern0pt}derives{\isachardot}{\kern0pt}entails}\ \isaconst{adr{\isacharunderscore}{\kern0pt}derives}\ {\isasymemptyset}\ \isavar{b}}%
}%
\SNIP{Hybrids-Paper-Statements:thm:pgf-adr-not-all-witness-0}{%
\isakeywordONE{thm}\isamarkupfalse%
\ pgf{\isacharunderscore}{\kern0pt}adr{\isacharunderscore}{\kern0pt}not{\isacharunderscore}{\kern0pt}all{\isacharunderscore}{\kern0pt}witness%
\isanewline%
}%
\SNIP{Hybrids-Paper-Statements:thm:pgf-adr-not-all-witness-1}{%
\isa{\isaconst{prf{\isacharunderscore}{\kern0pt}derives{\isachardot}{\kern0pt}entails}\ \isaconst{adr{\isacharunderscore}{\kern0pt}derives}\ {\isasymemptyset}\ {\isacharparenleft}{\kern0pt}\isactrlbold {\isasymnot}\isactrlbold A\ \isactrlbold {\isasymcdot}\ \isavar{u}{\isacharparenright}{\kern0pt}\ {\isasymLongrightarrow}\ {\isasymexists}\isabound{n}{\isachardot}{\kern0pt}\ \isaconst{prf{\isacharunderscore}{\kern0pt}derives{\isachardot}{\kern0pt}entails}\ \isaconst{adr{\isacharunderscore}{\kern0pt}derives}\ {\isasymemptyset}\ {\isacharparenleft}{\kern0pt}\isactrlbold {\isasymnot}\isavar{u}\ \isactrlbold {\isasymcdot}\ {\isacharparenleft}{\kern0pt}\isactrlbold n\isabound{n}{\isacharparenright}{\kern0pt}{\isacharparenright}{\kern0pt}}%
}%
\SNIP{Hybrids-Paper-Statements:thm:pgf-adr-no-fict-0}{%
\isakeywordONE{thm}\isamarkupfalse%
\ pgf{\isacharunderscore}{\kern0pt}adr{\isacharunderscore}{\kern0pt}no{\isacharunderscore}{\kern0pt}fict%
\isanewline%
}%
\SNIP{Hybrids-Paper-Statements:thm:pgf-adr-no-fict-1}{%
\isa{{\isasymnot}\ \isaconst{kst{\isacharunderscore}{\kern0pt}fict}\ {\isacharparenleft}{\kern0pt}\isaconst{prf{\isacharunderscore}{\kern0pt}derives{\isachardot}{\kern0pt}entails}\ \isaconst{adr{\isacharunderscore}{\kern0pt}derives}{\isacharparenright}{\kern0pt}\ \isavar{{\isasymphi}}}%
}%
\SNIP{Hybrids-Paper-Statements:thm:pgf-rga-hcMem-undecided-0}{%
\isakeywordONE{thm}\isamarkupfalse%
\ pgf{\isacharunderscore}{\kern0pt}rga{\isacharunderscore}{\kern0pt}hcMem{\isacharunderscore}{\kern0pt}undecided%
\isanewline%
}%
\SNIP{Hybrids-Paper-Statements:thm:pgf-rga-hcMem-undecided-1}{%
\isa{{\isasymexists}\isabound{x}{\isachardot}{\kern0pt}\ {\isasymnot}\ {\isasymemptyset}\ {\isasymturnstile}\ \isaconst{hcMem}\ \isactrlbold {\isadigit{0}}\ {\isacharparenleft}{\kern0pt}\isaconst{pgfC}\ {\isacharparenleft}{\kern0pt}\isactrlbold n\isabound{x}{\isacharparenright}{\kern0pt}{\isacharparenright}{\kern0pt}\ \isactrlbold B\ {\isasymand}\ {\isasymnot}\ \isaconst{pg{\isacharunderscore}{\kern0pt}cert}\ {\isacharparenleft}{\kern0pt}{\isasymturnstile}{\isacharparenright}{\kern0pt}\ \isaconst{pgfFam}}%
}%
\SNIP{Hybrids-Paper-Statements:thm:pgf-iga-hcMem-undecided-0}{%
\isakeywordONE{thm}\isamarkupfalse%
\ pgf{\isacharunderscore}{\kern0pt}iga{\isacharunderscore}{\kern0pt}hcMem{\isacharunderscore}{\kern0pt}undecided%
\isanewline%
}%
\SNIP{Hybrids-Paper-Statements:thm:pgf-iga-hcMem-undecided-1}{%
\isa{{\isasymexists}\isabound{x}{\isachardot}{\kern0pt}\ {\isasymnot}\ \isaconst{prf{\isacharunderscore}{\kern0pt}derives{\isachardot}{\kern0pt}entails}\ \isaconst{gi{\isachardot}{\kern0pt}derives}\ {\isasymemptyset}\ {\isacharparenleft}{\kern0pt}\isaconst{hcMem}\ \isactrlbold {\isadigit{0}}\ {\isacharparenleft}{\kern0pt}\isaconst{pgfC}\ {\isacharparenleft}{\kern0pt}\isactrlbold n\isabound{x}{\isacharparenright}{\kern0pt}{\isacharparenright}{\kern0pt}\ \isactrlbold B{\isacharparenright}{\kern0pt}\ {\isasymand}\ {\isasymnot}\ \isaconst{pg{\isacharunderscore}{\kern0pt}cert}\ {\isacharparenleft}{\kern0pt}\isaconst{prf{\isacharunderscore}{\kern0pt}derives{\isachardot}{\kern0pt}entails}\ \isaconst{gi{\isachardot}{\kern0pt}derives}{\isacharparenright}{\kern0pt}\ \isaconst{pgfFam}}%
}%
\SNIP{Hybrids-Paper-Statements:thm:pgf2-rga-hcMem-undecided-0}{%
\isakeywordONE{thm}\isamarkupfalse%
\ pgf{\isadigit{2}}{\isacharunderscore}{\kern0pt}rga{\isacharunderscore}{\kern0pt}hcMem{\isacharunderscore}{\kern0pt}undecided%
\isanewline%
}%
\SNIP{Hybrids-Paper-Statements:thm:pgf2-rga-hcMem-undecided-1}{%
\isa{{\isasymexists}\isabound{x}{\isachardot}{\kern0pt}\ \isabound{x}\ {\isasymin}\ {\isacharminus}{\kern0pt}\ \isaconst{diagK}\ {\isasymand}\ {\isasymnot}\ {\isasymemptyset}\ {\isasymturnstile}\ \isaconst{hcMem}\ \isaconst{hcEmpty}\ {\isacharparenleft}{\kern0pt}\isaconst{pgfC{\isadigit{2}}}\ {\isacharparenleft}{\kern0pt}\isactrlbold n\isabound{x}{\isacharparenright}{\kern0pt}{\isacharparenright}{\kern0pt}\ \isactrlbold B\ {\isasymand}\ {\isasymemptyset}\ {\isasymturnstile}\ \isaconst{trmHC}\ \isactrlbold {\isasymcdot}\ \isaconst{hcEmpty}\ {\isasymand}\ {\isasymemptyset}\ {\isasymturnstile}\ \isaconst{trmHC}\ \isactrlbold {\isasymcdot}\ \isaconst{pgfC{\isadigit{2}}}\ {\isacharparenleft}{\kern0pt}\isactrlbold n\isabound{x}{\isacharparenright}{\kern0pt}\ {\isasymand}\ {\isasymnot}\ \isaconst{pg{\isacharunderscore}{\kern0pt}cert}\ {\isacharparenleft}{\kern0pt}{\isasymturnstile}{\isacharparenright}{\kern0pt}\ \isaconst{pgfFam{\isadigit{2}}}}%
}%
\SNIP{Hybrids-Paper-Statements:thm:pgf2-iga-hcMem-undecided-0}{%
\isakeywordONE{thm}\isamarkupfalse%
\ pgf{\isadigit{2}}{\isacharunderscore}{\kern0pt}iga{\isacharunderscore}{\kern0pt}hcMem{\isacharunderscore}{\kern0pt}undecided%
\isanewline%
}%
\SNIP{Hybrids-Paper-Statements:thm:pgf2-iga-hcMem-undecided-1}{%
\isa{{\isasymexists}\isabound{x}{\isachardot}{\kern0pt}\ \isabound{x}\ {\isasymin}\ {\isacharminus}{\kern0pt}\ \isaconst{diagK}\ {\isasymand}\ {\isasymnot}\ \isaconst{prf{\isacharunderscore}{\kern0pt}derives{\isachardot}{\kern0pt}entails}\ \isaconst{gi{\isachardot}{\kern0pt}derives}\ {\isasymemptyset}\ {\isacharparenleft}{\kern0pt}\isaconst{hcMem}\ \isaconst{hcEmpty}\ {\isacharparenleft}{\kern0pt}\isaconst{pgfC{\isadigit{2}}}\ {\isacharparenleft}{\kern0pt}\isactrlbold n\isabound{x}{\isacharparenright}{\kern0pt}{\isacharparenright}{\kern0pt}\ \isactrlbold B{\isacharparenright}{\kern0pt}\ {\isasymand}\ \isaconst{prf{\isacharunderscore}{\kern0pt}derives{\isachardot}{\kern0pt}entails}\ \isaconst{gi{\isachardot}{\kern0pt}derives}\ {\isasymemptyset}\ {\isacharparenleft}{\kern0pt}\isaconst{trmHC}\ \isactrlbold {\isasymcdot}\ \isaconst{hcEmpty}{\isacharparenright}{\kern0pt}\ {\isasymand}\ \isaconst{prf{\isacharunderscore}{\kern0pt}derives{\isachardot}{\kern0pt}entails}\ \isaconst{gi{\isachardot}{\kern0pt}derives}\ {\isasymemptyset}\ {\isacharparenleft}{\kern0pt}\isaconst{trmHC}\ \isactrlbold {\isasymcdot}\ \isaconst{pgfC{\isadigit{2}}}\ {\isacharparenleft}{\kern0pt}\isactrlbold n\isabound{x}{\isacharparenright}{\kern0pt}{\isacharparenright}{\kern0pt}\ {\isasymand}\ {\isasymnot}\ \isaconst{pg{\isacharunderscore}{\kern0pt}cert}\ {\isacharparenleft}{\kern0pt}\isaconst{prf{\isacharunderscore}{\kern0pt}derives{\isachardot}{\kern0pt}entails}\ \isaconst{gi{\isachardot}{\kern0pt}derives}{\isacharparenright}{\kern0pt}\ \isaconst{pgfFam{\isadigit{2}}}}%
}%
\SNIP{Hybrids-Paper-Statements:thm:adr-separation-0}{%
\isakeywordONE{thm}\isamarkupfalse%
\ adr{\isacharunderscore}{\kern0pt}separation%
\isanewline%
}%
\SNIP{Hybrids-Paper-Statements:thm:adr-separation-1}{%
\isa{{\isasymnot}\ {\isasymemptyset}\ {\isasymturnstile}\ \isaconst{ConRGA}\ {\isasymand}\ \isaconst{prf{\isacharunderscore}{\kern0pt}derives{\isachardot}{\kern0pt}entails}\ \isaconst{adr{\isacharunderscore}{\kern0pt}derives}\ {\isasymemptyset}\ \isaconst{ConRGA}\ {\isasymand}\ {\isacharparenleft}{\kern0pt}{\isasymforall}\isabound{{\isasymGamma}}\ \isabound{c}{\isachardot}{\kern0pt}\ \isabound{{\isasymGamma}}\ {\isasymturnstile}\ \isabound{c}\ {\isasymlongrightarrow}\ \isaconst{prf{\isacharunderscore}{\kern0pt}derives{\isachardot}{\kern0pt}entails}\ \isaconst{adr{\isacharunderscore}{\kern0pt}derives}\ \isabound{{\isasymGamma}}\ \isabound{c}{\isacharparenright}{\kern0pt}\ {\isasymand}\ {\isasymnot}\ \isaconst{prf{\isacharunderscore}{\kern0pt}derives{\isachardot}{\kern0pt}entails}\ \isaconst{adr{\isacharunderscore}{\kern0pt}derives}\ {\isasymemptyset}\ {\isacharparenleft}{\kern0pt}\isactrlbold {\isadigit{0}}\ \isactrlbold {\isacharequal}{\kern0pt}\ \isactrlbold {\isadigit{1}}{\isacharparenright}{\kern0pt}}%
}%
\SNIP{Hybrids-Paper-Statements:thm:adi-ConIGA-0}{%
\isakeywordONE{thm}\isamarkupfalse%
\ adi{\isacharunderscore}{\kern0pt}ConIGA%
\isanewline%
}%
\SNIP{Hybrids-Paper-Statements:thm:adi-ConIGA-1}{%
\isa{\isaconst{prf{\isacharunderscore}{\kern0pt}derives{\isachardot}{\kern0pt}entails}\ \isaconst{adi{\isacharunderscore}{\kern0pt}derives}\ {\isasymemptyset}\ \isaconst{ConIGA}}%
}%
\SNIP{Hybrids-Paper-Statements:thm:adi-ConRGA-0}{%
\isakeywordONE{thm}\isamarkupfalse%
\ adi{\isacharunderscore}{\kern0pt}ConRGA%
\isanewline%
}%
\SNIP{Hybrids-Paper-Statements:thm:adi-ConRGA-1}{%
\isa{\isaconst{prf{\isacharunderscore}{\kern0pt}derives{\isachardot}{\kern0pt}entails}\ \isaconst{adi{\isacharunderscore}{\kern0pt}derives}\ {\isasymemptyset}\ \isaconst{ConRGA}}%
}%
\SNIP{Hybrids-Paper-Statements:thm:adi-separation-RGA-0}{%
\isakeywordONE{thm}\isamarkupfalse%
\ adi{\isacharunderscore}{\kern0pt}separation{\isacharunderscore}{\kern0pt}RGA%
\isanewline%
}%
\SNIP{Hybrids-Paper-Statements:thm:adi-separation-RGA-1}{%
\isa{{\isasymnot}\ {\isasymemptyset}\ {\isasymturnstile}\ \isaconst{ConRGA}\ {\isasymand}\ \isaconst{prf{\isacharunderscore}{\kern0pt}derives{\isachardot}{\kern0pt}entails}\ \isaconst{adi{\isacharunderscore}{\kern0pt}derives}\ {\isasymemptyset}\ \isaconst{ConRGA}\ {\isasymand}\ {\isacharparenleft}{\kern0pt}{\isasymforall}\isabound{{\isasymGamma}}\ \isabound{c}{\isachardot}{\kern0pt}\ \isabound{{\isasymGamma}}\ {\isasymturnstile}\ \isabound{c}\ {\isasymlongrightarrow}\ \isaconst{prf{\isacharunderscore}{\kern0pt}derives{\isachardot}{\kern0pt}entails}\ \isaconst{adi{\isacharunderscore}{\kern0pt}derives}\ \isabound{{\isasymGamma}}\ \isabound{c}{\isacharparenright}{\kern0pt}\ {\isasymand}\ {\isacharparenleft}{\kern0pt}{\isasymforall}\isabound{{\isasymGamma}}\ \isabound{c}{\isachardot}{\kern0pt}\ \isaconst{prf{\isacharunderscore}{\kern0pt}derives{\isachardot}{\kern0pt}entails}\ \isaconst{gi{\isachardot}{\kern0pt}derives}\ \isabound{{\isasymGamma}}\ \isabound{c}\ {\isasymlongrightarrow}\ \isaconst{prf{\isacharunderscore}{\kern0pt}derives{\isachardot}{\kern0pt}entails}\ \isaconst{adi{\isacharunderscore}{\kern0pt}derives}\ \isabound{{\isasymGamma}}\ \isabound{c}{\isacharparenright}{\kern0pt}\ {\isasymand}\ {\isasymnot}\ \isaconst{prf{\isacharunderscore}{\kern0pt}derives{\isachardot}{\kern0pt}entails}\ \isaconst{adi{\isacharunderscore}{\kern0pt}derives}\ {\isasymemptyset}\ {\isacharparenleft}{\kern0pt}\isactrlbold {\isadigit{0}}\ \isactrlbold {\isacharequal}{\kern0pt}\ \isactrlbold {\isadigit{1}}{\isacharparenright}{\kern0pt}}%
}%
\SNIP{Hybrids-Paper-Statements:thm:oga-no-witness-property-0}{%
\isakeywordONE{thm}\isamarkupfalse%
\ oga{\isacharunderscore}{\kern0pt}no{\isacharunderscore}{\kern0pt}witness{\isacharunderscore}{\kern0pt}property%
\isanewline%
}%
\SNIP{Hybrids-Paper-Statements:thm:oga-no-witness-property-1}{%
\isa{\isaconst{prf{\isacharunderscore}{\kern0pt}derives{\isachardot}{\kern0pt}entails}\ \isaconst{oga{\isachardot}{\kern0pt}derives}\ {\isasymemptyset}\ {\isacharparenleft}{\kern0pt}\isaconst{exq}\ \isaconst{ex{\isacharunderscore}{\kern0pt}psiO}{\isacharparenright}{\kern0pt}\ {\isasymand}\ {\isacharparenleft}{\kern0pt}{\isasymforall}\isabound{n}{\isachardot}{\kern0pt}\ {\isasymnot}\ \isaconst{prf{\isacharunderscore}{\kern0pt}derives{\isachardot}{\kern0pt}entails}\ \isaconst{oga{\isachardot}{\kern0pt}derives}\ {\isasymemptyset}\ {\isacharparenleft}{\kern0pt}\isaconst{bsub}\ {\isacharparenleft}{\kern0pt}\isactrlbold n\isabound{n}{\isacharparenright}{\kern0pt}\ \isaconst{ex{\isacharunderscore}{\kern0pt}psiO}{\isacharparenright}{\kern0pt}{\isacharparenright}{\kern0pt}}%
}%
\SNIP{Hybrids-Paper-Statements:thm:gtg-hf-no-univF-0}{%
\isakeywordONE{thm}\isamarkupfalse%
\ gtg{\isacharunderscore}{\kern0pt}hf{\isacharunderscore}{\kern0pt}no{\isacharunderscore}{\kern0pt}univF%
\isanewline%
}%
\SNIP{Hybrids-Paper-Statements:thm:gtg-hf-no-univF-1}{%
\isa{{\isasymnot}\ \isaconst{gzf{\isacharunderscore}{\kern0pt}frm{\isachardot}{\kern0pt}gml{\isacharunderscore}{\kern0pt}psat}\ \isaconst{hmem}\ \isavar{{\isasymeta}}\ \isaconst{gml{\isacharunderscore}{\kern0pt}uZF}\ \isaconst{True}}%
}%
\SNIP{Hybrids-Paper-Statements:thm:gtg-zero-fin-not-T-0}{%
\isakeywordONE{thm}\isamarkupfalse%
\ gtg{\isacharunderscore}{\kern0pt}zero{\isacharunderscore}{\kern0pt}fin{\isacharunderscore}{\kern0pt}not{\isacharunderscore}{\kern0pt}T%
\isanewline%
}%
\SNIP{Hybrids-Paper-Statements:thm:gtg-zero-fin-not-T-1}{%
\isa{\isaconst{PInf}\ {\isasymnotin}\ \isavar{gp}\ {\isasymLongrightarrow}\ {\isasymnot}\ \isaconst{gtg{\isacharunderscore}{\kern0pt}ent}\ \isavar{gp}\ {\isacharparenleft}{\kern0pt}\isaconst{TwN}\ {\isadigit{0}}{\isacharparenright}{\kern0pt}\ {\isacharbraceleft}{\kern0pt}{\isacharbar}{\kern0pt}{\isacharbar}{\kern0pt}{\isacharbraceright}{\kern0pt}\ {\isacharparenleft}{\kern0pt}\isaconst{gset{\isacharunderscore}{\kern0pt}ops{\isachardot}{\kern0pt}gtg{\isacharunderscore}{\kern0pt}T}\ \isaconst{gzEq}\ \isaconst{gzMem}\ \isaconst{gzAll}\ \isavar{k}{\isacharparenright}{\kern0pt}}%
}%
\SNIP{Hybrids-Paper-Statements:thm:gtg-zero-fin-not-A-0}{%
\isakeywordONE{thm}\isamarkupfalse%
\ gtg{\isacharunderscore}{\kern0pt}zero{\isacharunderscore}{\kern0pt}fin{\isacharunderscore}{\kern0pt}not{\isacharunderscore}{\kern0pt}A%
\isanewline%
}%
\SNIP{Hybrids-Paper-Statements:thm:gtg-zero-fin-not-A-1}{%
\isa{\isaconst{PInf}\ {\isasymnotin}\ \isavar{gp}\ {\isasymLongrightarrow}\ {\isasymnot}\ \isaconst{gtg{\isacharunderscore}{\kern0pt}ent}\ \isavar{gp}\ {\isacharparenleft}{\kern0pt}\isaconst{TwN}\ {\isadigit{0}}{\isacharparenright}{\kern0pt}\ {\isacharbraceleft}{\kern0pt}{\isacharbar}{\kern0pt}{\isacharbar}{\kern0pt}{\isacharbraceright}{\kern0pt}\ {\isacharparenleft}{\kern0pt}\isaconst{gset{\isacharunderscore}{\kern0pt}ops{\isachardot}{\kern0pt}gtg{\isacharunderscore}{\kern0pt}A}\ \isaconst{gzEq}\ \isaconst{gzMem}\ \isaconst{gzAll}{\isacharparenright}{\kern0pt}}%
}%
\SNIP{Hybrids-Paper-Statements:thm:gtg-zero-fin-not-exUF-0}{%
\isakeywordONE{thm}\isamarkupfalse%
\ gtg{\isacharunderscore}{\kern0pt}zero{\isacharunderscore}{\kern0pt}fin{\isacharunderscore}{\kern0pt}not{\isacharunderscore}{\kern0pt}exUF%
\isanewline%
}%
\SNIP{Hybrids-Paper-Statements:thm:gtg-zero-fin-not-exUF-1}{%
\isa{\isaconst{PInf}\ {\isasymnotin}\ \isavar{gp}\ {\isasymLongrightarrow}\ {\isasymnot}\ \isaconst{gzf{\isacharunderscore}{\kern0pt}ent}\ \isavar{gp}\ {\isacharbraceleft}{\kern0pt}{\isacharbar}{\kern0pt}{\isacharbar}{\kern0pt}{\isacharbraceright}{\kern0pt}\ \isaconst{gtg{\isacharunderscore}{\kern0pt}exUF}}%
}%
\SNIP{Hybrids-Paper-Statements:thm:gtgc-tbl-def-0}{%
\isakeywordONE{thm}\isamarkupfalse%
\ gtgc{\isacharunderscore}{\kern0pt}tbl{\isacharunderscore}{\kern0pt}def%
\isanewline%
}%
\SNIP{Hybrids-Paper-Statements:thm:gtgc-tbl-def-1}{%
\isa{\isaconst{gtgc{\isacharunderscore}{\kern0pt}tbl}\ \isavar{Ps}\ {\isasymequiv}\ \isaconst{map}\ \isaconst{cz{\isacharunderscore}{\kern0pt}sgIdx}\ {\isacharparenleft}{\kern0pt}{\isacharparenleft}{\kern0pt}{\isacharparenleft}{\kern0pt}\isaconst{cz{\isacharunderscore}{\kern0pt}tbl{\isadigit{1}}{\isadigit{7}}X}\ {\isacharat}{\kern0pt}\ \isaconst{cz{\isacharunderscore}{\kern0pt}axBlkX}{\isacharparenright}{\kern0pt}\ {\isacharat}{\kern0pt}\ {\isacharbrackleft}{\kern0pt}\isaconst{cz{\isacharunderscore}{\kern0pt}axIdx}\ {\isacharparenleft}{\kern0pt}\isaconst{zf{\isacharunderscore}{\kern0pt}syntax{\isachardot}{\kern0pt}zf{\isacharunderscore}{\kern0pt}ac}\ {\isasymlbrace}\isaconst{roNot}{\isasymrbrace}\ {\isasymlbrace}\isaconst{roOr}{\isasymrbrace}\ {\isasymlbrace}\isaconst{roEq}{\isasymrbrace}\ {\isadigit{1}}{\isadigit{0}}\ {\isadigit{1}}{\isadigit{1}}{\isacharparenright}{\kern0pt}{\isacharbrackright}{\kern0pt}{\isacharparenright}{\kern0pt}\ {\isacharat}{\kern0pt}\ \isaconst{map}\ \isaconst{cz{\isacharunderscore}{\kern0pt}axIdx}\ \isavar{Ps}{\isacharparenright}{\kern0pt}}%
}%
\SNIP{Hybrids-Paper-Statements:thm:gtgc-accept-badE-0}{%
\isakeywordONE{thm}\isamarkupfalse%
\ gtgc{\isacharunderscore}{\kern0pt}accept{\isacharunderscore}{\kern0pt}badE%
\isanewline%
}%
\SNIP{Hybrids-Paper-Statements:thm:gtgc-accept-badE-1}{%
\isa{{\isasymlbrakk}\isaconst{prf{\isacharunderscore}{\kern0pt}derives{\isachardot}{\kern0pt}valid}\ {\isacharparenleft}{\kern0pt}\isaconst{cz{\isacharunderscore}{\kern0pt}DR}\ {\isacharparenleft}{\kern0pt}\isaconst{gtgc{\isacharunderscore}{\kern0pt}rel}\ \isavar{Ps}{\isacharparenright}{\kern0pt}{\isacharparenright}{\kern0pt}\ \isavar{Q}{\isacharsemicolon}{\kern0pt}\ \isavar{Q}\ {\isasymC}{\isasymlbrakk}{\isacharbraceleft}{\kern0pt}{\isacharbar}{\kern0pt}{\isacharbar}{\kern0pt}{\isacharbraceright}{\kern0pt}\ {\isasymturnstile}\ \isactrlbold {\isasymnot}\isactrlbold v\isactrlsub {\isadigit{0}}\ \isactrlbold {\isacharequal}{\kern0pt}\ \isactrlbold v\isactrlsub {\isadigit{0}}{\isasymrbrakk}{\isasymrbrakk}\ {\isasymLongrightarrow}\ {\isasymexists}\isabound{L}{\isachardot}{\kern0pt}\ {\isasymemptyset}\ {\isasymturnstile}\ \isaconst{iChkD}\ {\isacharparenleft}{\kern0pt}\isaconst{drvChkIdxG}\ {\isacharparenleft}{\kern0pt}\isaconst{gtgc{\isacharunderscore}{\kern0pt}tbl}\ \isavar{Ps}{\isacharparenright}{\kern0pt}{\isacharparenright}{\kern0pt}\ {\isacharparenleft}{\kern0pt}\isactrlbold n\isabound{L}{\isacharparenright}{\kern0pt}\ \isaconst{cz{\isacharunderscore}{\kern0pt}badE}}%
}%
\SNIP{Hybrids-Paper-Statements:thm:gtgc-crows-exact-0}{%
\isakeywordONE{thm}\isamarkupfalse%
\ gtgc{\isacharunderscore}{\kern0pt}crows{\isacharunderscore}{\kern0pt}exact%
\isanewline%
}%
\SNIP{Hybrids-Paper-Statements:thm:gtgc-crows-exact-1}{%
\isa{\isaconst{crows{\isacharunderscore}{\kern0pt}exact}\ {\isacharparenleft}{\kern0pt}\isaconst{gtgc{\isacharunderscore}{\kern0pt}tbl}\ \isavar{Ps}{\isacharparenright}{\kern0pt}\ {\isacharparenleft}{\kern0pt}\isaconst{cz{\isacharunderscore}{\kern0pt}relS{\isacharprime}{\kern0pt}}\ \isaconst{True}\ {\isacharat}{\kern0pt}\ \isaconst{map}\ {\isacharparenleft}{\kern0pt}{\isasymlambda}\isabound{{\isasymphi}}{\isachardot}{\kern0pt}\ \isaconst{cz{\isacharunderscore}{\kern0pt}grd}\ {\isacharparenleft}{\kern0pt}\isaconst{cz{\isacharunderscore}{\kern0pt}rel{\isacharunderscore}{\kern0pt}axC}\ \isabound{{\isasymphi}}{\isacharparenright}{\kern0pt}{\isacharparenright}{\kern0pt}\ \isavar{Ps}{\isacharparenright}{\kern0pt}\ \isaconst{cz{\isacharunderscore}{\kern0pt}ngd}}%
}%
\SNIP{Hybrids-Paper-Statements:context:gzfW-D-0}{%
\isakeywordONE{context}\isamarkupfalse%
\ gzfW{\isacharunderscore}{\kern0pt}D%
}%
\SNIP{Hybrids-Paper-Statements:thm:gz-zf-embed-dec-0}{%
\isakeywordONE{thm}\isamarkupfalse%
\ gz{\isacharunderscore}{\kern0pt}zf{\isacharunderscore}{\kern0pt}embed{\isacharunderscore}{\kern0pt}dec%
\isanewline%
}%
\SNIP{Hybrids-Paper-Statements:thm:gz-zf-embed-dec-1}{%
\isa{{\isasymlbrakk}\isaconst{prf{\isacharunderscore}{\kern0pt}derives{\isachardot}{\kern0pt}valid}\ {\isacharparenleft}{\kern0pt}\isaconst{gz{\isacharunderscore}{\kern0pt}zder}\ {\isacharparenleft}{\kern0pt}{\isasymlambda}\isabound{a}{\isachardot}{\kern0pt}\ \isafree{Dt}\ {\isacharparenleft}{\kern0pt}\isaconst{gz{\isacharunderscore}{\kern0pt}tr}\ \isabound{a}{\isacharparenright}{\kern0pt}{\isacharparenright}{\kern0pt}\ \isaconst{gz{\isacharunderscore}{\kern0pt}axD}\ \isavar{wac}{\isacharparenright}{\kern0pt}\ \isavar{P}{\isacharsemicolon}{\kern0pt}\ \isaconst{zf{\isacharunderscore}{\kern0pt}syntax{\isachardot}{\kern0pt}zz{\isacharunderscore}{\kern0pt}zwf{\isacharunderscore}{\kern0pt}prf}\ {\isasymlbrace}\isaconst{roNot}{\isasymrbrace}\ {\isasymlbrace}\isaconst{roOr}{\isasymrbrace}\ {\isasymlbrace}\isaconst{roEq}{\isasymrbrace}\ {\isadigit{1}}{\isadigit{0}}\ {\isadigit{1}}{\isadigit{1}}\ \isavar{P}{\isacharsemicolon}{\kern0pt}\ \isavar{P}\ {\isasymC}{\isasymlbrakk}\isavar{{\isasymGamma}}\ {\isasymturnstile}\ \isavar{c}{\isasymrbrakk}{\isasymrbrakk}\ {\isasymLongrightarrow}\ \isaconst{gz{\isacharunderscore}{\kern0pt}J}\ \isavar{{\isasymGamma}}\ \isavar{c}}%
}%
\SNIP{Hybrids-Paper-Statements:context:oga-0}{%
\isakeywordONE{context}\isamarkupfalse%
\ oga%
}%
\SNIP{Hybrids-Paper-Statements:thm:gz-zf-embed-hf-oga-0}{%
\isakeywordONE{thm}\isamarkupfalse%
\ gz{\isacharunderscore}{\kern0pt}zf{\isacharunderscore}{\kern0pt}embed{\isacharunderscore}{\kern0pt}hf{\isacharunderscore}{\kern0pt}oga%
\isanewline%
}%
\SNIP{Hybrids-Paper-Statements:thm:gz-zf-embed-hf-oga-1}{%
\isa{{\isasymlbrakk}\isaconst{prf{\isacharunderscore}{\kern0pt}derives{\isachardot}{\kern0pt}valid}\ {\isacharparenleft}{\kern0pt}\isaconst{gz{\isacharunderscore}{\kern0pt}zder}\ {\isacharparenleft}{\kern0pt}{\isasymlambda}{\isacharunderscore}{\kern0pt}{\isachardot}{\kern0pt}\ \isaconst{True}{\isacharparenright}{\kern0pt}\ {\isacharparenleft}{\kern0pt}{\isasymlambda}\isabound{c}{\isachardot}{\kern0pt}\ \isabound{c}\ {\isasymnoteq}\ \isaconst{zf{\isacharunderscore}{\kern0pt}syntax{\isachardot}{\kern0pt}zf{\isacharunderscore}{\kern0pt}inf}\ {\isasymlbrace}\isaconst{roNot}{\isasymrbrace}\ {\isasymlbrace}\isaconst{roOr}{\isasymrbrace}\ {\isasymlbrace}\isaconst{roEq}{\isasymrbrace}\ {\isadigit{1}}{\isadigit{0}}\ {\isadigit{1}}{\isadigit{1}}{\isacharparenright}{\kern0pt}\ \isavar{wac}{\isacharparenright}{\kern0pt}\ \isavar{P}{\isacharsemicolon}{\kern0pt}\ \isaconst{zf{\isacharunderscore}{\kern0pt}syntax{\isachardot}{\kern0pt}zz{\isacharunderscore}{\kern0pt}zwf{\isacharunderscore}{\kern0pt}prf}\ {\isasymlbrace}\isaconst{roNot}{\isasymrbrace}\ {\isasymlbrace}\isaconst{roOr}{\isasymrbrace}\ {\isasymlbrace}\isaconst{roEq}{\isasymrbrace}\ {\isadigit{1}}{\isadigit{0}}\ {\isadigit{1}}{\isadigit{1}}\ \isavar{P}{\isacharsemicolon}{\kern0pt}\ \isavar{P}\ {\isasymC}{\isasymlbrakk}{\isacharbraceleft}{\kern0pt}{\isacharbar}{\kern0pt}{\isacharbar}{\kern0pt}{\isacharbraceright}{\kern0pt}\ {\isasymturnstile}\ \isavar{c}{\isasymrbrakk}{\isacharsemicolon}{\kern0pt}\ {\isasymAnd}\isabound{i}{\isachardot}{\kern0pt}\ {\isasymnot}\ \isaconst{free}\ \isabound{i}\ \isavar{c}{\isasymrbrakk}\ {\isasymLongrightarrow}\ {\isacharbraceleft}{\kern0pt}{\isacharbar}{\kern0pt}{\isacharbar}{\kern0pt}{\isacharbraceright}{\kern0pt}\ {\isasymturnstile}\ \isaconst{gO{\isachardot}{\kern0pt}hfR{\isachardot}{\kern0pt}gz{\isacharunderscore}{\kern0pt}tr}\ \isavar{c}}%
}%
\SNIP{Hybrids-Paper-Statements:context:gzf-eval-0}{%
\isakeywordONE{context}\isamarkupfalse%
\ gzf{\isacharunderscore}{\kern0pt}eval%
}%
\SNIP{Hybrids-Paper-Statements:thm:gzf-sound-0}{%
\isakeywordONE{thm}\isamarkupfalse%
\ gzf{\isacharunderscore}{\kern0pt}sound%
\isanewline%
}%
\SNIP{Hybrids-Paper-Statements:thm:gzf-sound-1}{%
\isa{\isaconst{full{\isacharunderscore}{\kern0pt}zf{\isacharunderscore}{\kern0pt}model}\ \isafree{mem}\ \isafree{memp}\ \isafree{mpair}\ \isafree{muni}\ \isafree{mpow}\ \isafree{mrep}\ \isafree{msep}\ \isafree{mch}\ \isafree{momg}\ {\isasymLongrightarrow}\ {\isasymnot}\ \isaconst{gzf{\isacharunderscore}{\kern0pt}ent}\ \isavar{gp}\ {\isacharbraceleft}{\kern0pt}{\isacharbar}{\kern0pt}{\isacharbar}{\kern0pt}{\isacharbraceright}{\kern0pt}\ {\isacharparenleft}{\kern0pt}\isactrlbold {\isadigit{0}}\ \isactrlbold {\isacharequal}{\kern0pt}\ \isactrlbold {\isadigit{1}}{\isacharparenright}{\kern0pt}}%
}%
\SNIP{Hybrids-Paper-Statements:thm:gzf-arith-true-0}{%
\isakeywordONE{thm}\isamarkupfalse%
\ gzf{\isacharunderscore}{\kern0pt}arith{\isacharunderscore}{\kern0pt}true%
\isanewline%
}%
\SNIP{Hybrids-Paper-Statements:thm:gzf-arith-true-1}{%
\isa{{\isasymlbrakk}\isaconst{full{\isacharunderscore}{\kern0pt}zf{\isacharunderscore}{\kern0pt}model}\ \isafree{mem}\ \isafree{memp}\ \isafree{mpair}\ \isafree{muni}\ \isafree{mpow}\ \isafree{mrep}\ \isafree{msep}\ \isafree{mch}\ \isafree{momg}{\isacharsemicolon}{\kern0pt}\ \isaconst{gzf{\isacharunderscore}{\kern0pt}ent}\ \isavar{gp}\ {\isacharbraceleft}{\kern0pt}{\isacharbar}{\kern0pt}{\isacharbar}{\kern0pt}{\isacharbraceright}{\kern0pt}\ \isavar{c}{\isacharsemicolon}{\kern0pt}\ \isaconst{wft}\ \isavar{c}{\isacharsemicolon}{\kern0pt}\ \isaconst{Syntax{\isacharunderscore}{\kern0pt}Term{\isachardot}{\kern0pt}closed}\ \isavar{c}{\isasymrbrakk}\ {\isasymLongrightarrow}\ \isaconst{omv}\ \isavar{c}\ {\isasymlbrace}\isaconst{True}{\isasymrbrace}}%
}%
\SNIP{Hybrids-Paper-Statements:thm:gz-wmodel-of-0}{%
\isakeywordONE{thm}\isamarkupfalse%
\ gz{\isacharunderscore}{\kern0pt}wmodel{\isacharunderscore}{\kern0pt}of%
\isanewline%
}%
\SNIP{Hybrids-Paper-Statements:thm:gz-wmodel-of-1}{%
\isa{\isaconst{full{\isacharunderscore}{\kern0pt}zf{\isacharunderscore}{\kern0pt}model}\ \isafree{mem}\ \isafree{memp}\ \isafree{mpair}\ \isafree{muni}\ \isafree{mpow}\ \isafree{mrep}\ \isafree{msep}\ \isafree{mch}\ \isafree{momg}\ {\isasymLongrightarrow}\ \isaconst{gz{\isacharunderscore}{\kern0pt}wmodel}\ \isafree{mem}\ \isafree{memp}\ \isafree{mpair}\ \isafree{muni}\ \isafree{mpow}\ \isafree{mrep}\ \isafree{msep}\ \isafree{momg}\ \isafree{mch}}%
}%
\SNIP{Hybrids-Paper-Statements:thm:gzcm-inst1-0}{%
\isakeywordONE{thm}\isamarkupfalse%
\ gzcm{\isacharunderscore}{\kern0pt}inst{\isadigit{1}}%
\isanewline%
}%
\SNIP{Hybrids-Paper-Statements:thm:gzcm-inst1-1}{%
\isa{\isaconst{full{\isacharunderscore}{\kern0pt}zf{\isacharunderscore}{\kern0pt}model}\ \isafree{mem}\ \isafree{memp}\ \isafree{mpair}\ \isafree{muni}\ \isafree{mpow}\ \isafree{mrep}\ \isafree{msep}\ \isafree{mch}\ \isafree{momg}\ {\isasymLongrightarrow}\ \isaconst{gzcm{\isacharunderscore}{\kern0pt}model{\isadigit{1}}}\ \isafree{mem}\ \isafree{memp}\ \isafree{mpair}\ \isafree{muni}\ \isafree{mpow}\ \isafree{mrep}\ \isafree{msep}\ \isafree{momg}\ \isafree{mch}\ \isaconst{gzh}\ \isaconst{gzv}\ {\isacharparenleft}{\kern0pt}\isaconst{gzcmS}\ \isafree{mem}\ \isaconst{gzv}{\isacharparenright}{\kern0pt}\ {\isacharparenleft}{\kern0pt}\isaconst{gzcmR}\ \isafree{mem}\ \isaconst{gzv}{\isacharparenright}{\kern0pt}\ \isaconst{ev{\isadigit{0}}{\isachardot}{\kern0pt}gzcmMotE}}%
}%
\SNIP{Hybrids-Paper-Statements:context:gz-fpmodel-0}{%
\isakeywordONE{context}\isamarkupfalse%
\ gz{\isacharunderscore}{\kern0pt}fpmodel%
}%
\SNIP{Hybrids-Paper-Statements:thm:gzf-sound-A-0}{%
\isakeywordONE{thm}\isamarkupfalse%
\ gzf{\isacharunderscore}{\kern0pt}sound{\isacharunderscore}{\kern0pt}A%
\isanewline%
}%
\SNIP{Hybrids-Paper-Statements:thm:gzf-sound-A-1}{%
\isa{{\isasymnot}\ \isaconst{gzf{\isacharunderscore}{\kern0pt}ent}\ \isavar{gp}\ {\isacharbraceleft}{\kern0pt}{\isacharbar}{\kern0pt}{\isacharbar}{\kern0pt}{\isacharbraceright}{\kern0pt}\ {\isacharparenleft}{\kern0pt}\isactrlbold {\isadigit{0}}\ \isactrlbold {\isacharequal}{\kern0pt}\ \isactrlbold {\isadigit{1}}{\isacharparenright}{\kern0pt}}%
}%
\SNIP{Hybrids-Paper-Statements:context:gzcm-model2-0}{%
\isakeywordONE{context}\isamarkupfalse%
\ gzcm{\isacharunderscore}{\kern0pt}model{\isadigit{2}}%
}%
\SNIP{Hybrids-Paper-Statements:thm:gzcm-fpmodel-0}{%
\isakeywordONE{thm}\isamarkupfalse%
\ gzcm{\isacharunderscore}{\kern0pt}fpmodel%
\isanewline%
}%
\SNIP{Hybrids-Paper-Statements:thm:gzcm-fpmodel-1}{%
\isa{\isaconst{gz{\isacharunderscore}{\kern0pt}fpmodel}\ \isafree{mem}\ \isafree{memp}\ \isafree{mpair}\ \isafree{muni}\ \isafree{mpow}\ \isafree{mrep}\ \isafree{msep}\ \isafree{momg}\ \isafree{mch}\ \isafree{gzh}\ \isafree{gzv}}%
}%
\SNIP{Hybrids-Paper-Statements:thm:gzcm-sound2-0}{%
\isakeywordONE{thm}\isamarkupfalse%
\ gzcm{\isacharunderscore}{\kern0pt}sound{\isadigit{2}}%
\isanewline%
}%
\SNIP{Hybrids-Paper-Statements:thm:gzcm-sound2-1}{%
\isa{{\isasymnot}\ \isaconst{gzf{\isacharunderscore}{\kern0pt}ent}\ \isavar{gp}\ {\isacharbraceleft}{\kern0pt}{\isacharbar}{\kern0pt}{\isacharbar}{\kern0pt}{\isacharbraceright}{\kern0pt}\ {\isacharparenleft}{\kern0pt}\isactrlbold {\isadigit{0}}\ \isactrlbold {\isacharequal}{\kern0pt}\ \isactrlbold {\isadigit{1}}{\isacharparenright}{\kern0pt}}%
}%
\SNIP{Hybrids-Paper-Statements:context:gzcm-model1-0}{%
\isakeywordONE{context}\isamarkupfalse%
\ gzcm{\isacharunderscore}{\kern0pt}model{\isadigit{1}}%
}%
\SNIP{Hybrids-Paper-Statements:thm:gzcm-tier2-0}{%
\isakeywordONE{thm}\isamarkupfalse%
\ gzcm{\isacharunderscore}{\kern0pt}tier{\isadigit{2}}%
\isanewline%
}%
\SNIP{Hybrids-Paper-Statements:thm:gzcm-tier2-1}{%
\isa{\isaconst{gzcm{\isacharunderscore}{\kern0pt}model{\isadigit{2}}}\ \isafree{mem}\ \isafree{memp}\ \isafree{mpair}\ \isafree{muni}\ \isafree{mpow}\ \isafree{mrep}\ \isafree{msep}\ \isafree{momg}\ \isafree{mch}\ \isafree{gzh}\ \isafree{gzv}\ \isafree{ClsS}\ \isafree{ClsR}}%
}%
\SNIP{Hybrids-Paper-Statements:context:sat-gzf-0}{%
\isakeywordONE{context}\isamarkupfalse%
\ sat{\isacharunderscore}{\kern0pt}gzf%
}%
\SNIP{Hybrids-Paper-Statements:thm:sat-tarski-0}{%
\isakeywordONE{thm}\isamarkupfalse%
\ sat{\isacharunderscore}{\kern0pt}tarski%
\isanewline%
}%
\SNIP{Hybrids-Paper-Statements:thm:sat-tarski-1}{%
\isa{{\isasymlbrakk}\isaconst{zf{\isacharunderscore}{\kern0pt}syntax{\isachardot}{\kern0pt}zz{\isacharunderscore}{\kern0pt}zwf}\ {\isasymlbrace}\isaconst{roNot}{\isasymrbrace}\ {\isasymlbrace}\isaconst{roOr}{\isasymrbrace}\ {\isasymlbrace}\isaconst{roEq}{\isasymrbrace}\ {\isadigit{1}}{\isadigit{0}}\ {\isadigit{1}}{\isadigit{1}}\ \isavar{{\isasymphi}}{\isacharsemicolon}{\kern0pt}\ \isaconst{fresh}\ {\isacharparenleft}{\kern0pt}\isaconst{length}\ \isavar{ts}{\isacharparenright}{\kern0pt}\ \isavar{{\isasymphi}}{\isacharsemicolon}{\kern0pt}\ \isaconst{wfcW}\ {\isacharparenleft}{\kern0pt}\isaconst{sgk{\isachardot}{\kern0pt}wftx}\ \isaconst{gzE}{\isacharparenright}{\kern0pt}\ \isavar{{\isasymGamma}}{\isacharsemicolon}{\kern0pt}\ \isaconst{sgk{\isachardot}{\kern0pt}gzf{\isacharunderscore}{\kern0pt}ent}\ \isafree{gp}\ \isavar{{\isasymGamma}}\ {\isacharparenleft}{\kern0pt}\isaconst{sgk{\isachardot}{\kern0pt}gzS}\ \isavar{e}{\isacharparenright}{\kern0pt}{\isacharsemicolon}{\kern0pt}\ {\isasymAnd}\isabound{i}{\isachardot}{\kern0pt}\ \isabound{i}\ {\isacharless}{\kern0pt}\ \isaconst{length}\ \isavar{ts}\ {\isasymLongrightarrow}\ \isaconst{sgk{\isachardot}{\kern0pt}gzf{\isacharunderscore}{\kern0pt}ent}\ \isafree{gp}\ \isavar{{\isasymGamma}}\ {\isacharparenleft}{\kern0pt}\isaconst{sgk{\isachardot}{\kern0pt}gzEq}\ {\isacharparenleft}{\kern0pt}\isaconst{sgk{\isachardot}{\kern0pt}kfe{\isachardot}{\kern0pt}prj}\ {\isacharparenleft}{\kern0pt}\isaconst{sgk{\isachardot}{\kern0pt}trm{\isacharunderscore}{\kern0pt}num}\ \isabound{i}{\isacharparenright}{\kern0pt}\ \isavar{e}{\isacharparenright}{\kern0pt}\ {\isacharparenleft}{\kern0pt}\isavar{ts}\ {\isacharbang}{\kern0pt}\ \isabound{i}{\isacharparenright}{\kern0pt}{\isacharparenright}{\kern0pt}{\isasymrbrakk}\ {\isasymLongrightarrow}\ \isaconst{sgk{\isachardot}{\kern0pt}zsx{\isacharunderscore}{\kern0pt}bic}\ \isavar{{\isasymGamma}}\ {\isacharparenleft}{\kern0pt}\isaconst{sgk{\isachardot}{\kern0pt}kst{\isachardot}{\kern0pt}zsx{\isacharunderscore}{\kern0pt}Sat}\ {\isacharparenleft}{\kern0pt}\isaconst{sgk{\isachardot}{\kern0pt}trm{\isacharunderscore}{\kern0pt}num}\ {\isasymlbrace}\isavar{{\isasymphi}}{\isasymrbrace}{\isacharparenright}{\kern0pt}\ \isavar{e}{\isacharparenright}{\kern0pt}\ {\isacharparenleft}{\kern0pt}\isaconst{gzms}\ \isavar{ts}\ {\isasymdownharpoonleft}\ \isaconst{sgk{\isachardot}{\kern0pt}gz{\isacharunderscore}{\kern0pt}tr}\ \isavar{{\isasymphi}}{\isacharparenright}{\kern0pt}}%
}%
\SNIP{Hybrids-Paper-Statements:context:sat-gzf-tot-0}{%
\isakeywordONE{context}\isamarkupfalse%
\ sat{\isacharunderscore}{\kern0pt}gzf{\isacharunderscore}{\kern0pt}tot%
}%
\SNIP{Hybrids-Paper-Statements:thm:sat-TOT-0}{%
\isakeywordONE{thm}\isamarkupfalse%
\ sat{\isacharunderscore}{\kern0pt}TOT%
\isanewline%
}%
\SNIP{Hybrids-Paper-Statements:thm:sat-TOT-1}{%
\isa{{\isasymlbrakk}\isaconst{wfcW}\ {\isacharparenleft}{\kern0pt}\isaconst{sgk{\isachardot}{\kern0pt}wftx}\ \isaconst{gzE}{\isacharparenright}{\kern0pt}\ \isavar{{\isasymGamma}}{\isacharsemicolon}{\kern0pt}\ \isaconst{sgk{\isachardot}{\kern0pt}gzf{\isacharunderscore}{\kern0pt}ent}\ \isafree{gp}\ \isavar{{\isasymGamma}}\ {\isacharparenleft}{\kern0pt}\isaconst{sgk{\isachardot}{\kern0pt}trmNat}\ \isavar{c}{\isacharparenright}{\kern0pt}{\isacharsemicolon}{\kern0pt}\ \isaconst{sgk{\isachardot}{\kern0pt}wft}\ \isavar{c}{\isacharsemicolon}{\kern0pt}\ \isaconst{sgk{\isachardot}{\kern0pt}gzf{\isacharunderscore}{\kern0pt}ent}\ \isafree{gp}\ \isavar{{\isasymGamma}}\ {\isacharparenleft}{\kern0pt}\isaconst{sgk{\isachardot}{\kern0pt}gzS}\ \isavar{e}{\isacharparenright}{\kern0pt}{\isasymrbrakk}\ {\isasymLongrightarrow}\ \isaconst{sgk{\isachardot}{\kern0pt}gzf{\isacharunderscore}{\kern0pt}ent}\ \isafree{gp}\ \isavar{{\isasymGamma}}\ {\isacharparenleft}{\kern0pt}\isaconst{sgk{\isachardot}{\kern0pt}trmTypeBool}\ {\isacharparenleft}{\kern0pt}\isaconst{sgk{\isachardot}{\kern0pt}kst{\isachardot}{\kern0pt}zsx{\isacharunderscore}{\kern0pt}Sat}\ \isavar{c}\ \isavar{e}{\isacharparenright}{\kern0pt}{\isacharparenright}{\kern0pt}}%
}%
\SNIP{Hybrids-Paper-Statements:thm:zsx-ax-In-at-0}{%
\isakeywordONE{thm}\isamarkupfalse%
\ zsx{\isacharunderscore}{\kern0pt}ax{\isacharunderscore}{\kern0pt}In{\isacharunderscore}{\kern0pt}at%
\isanewline%
}%
\SNIP{Hybrids-Paper-Statements:thm:zsx-ax-In-at-1}{%
\isa{\isaconst{sgk{\isachardot}{\kern0pt}gzf{\isacharunderscore}{\kern0pt}ent}\ \isafree{gp}\ {\isasymemptyset}\ \isaconst{sgk{\isachardot}{\kern0pt}satx{\isacharunderscore}{\kern0pt}axIn}}%
}%
\SNIP{Hybrids-Paper-Statements:thm:zsx-ax-Eq-at-0}{%
\isakeywordONE{thm}\isamarkupfalse%
\ zsx{\isacharunderscore}{\kern0pt}ax{\isacharunderscore}{\kern0pt}Eq{\isacharunderscore}{\kern0pt}at%
\isanewline%
}%
\SNIP{Hybrids-Paper-Statements:thm:zsx-ax-Eq-at-1}{%
\isa{\isaconst{sgk{\isachardot}{\kern0pt}gzf{\isacharunderscore}{\kern0pt}ent}\ \isafree{gp}\ {\isasymemptyset}\ \isaconst{sgk{\isachardot}{\kern0pt}satx{\isacharunderscore}{\kern0pt}axEq}}%
}%
\SNIP{Hybrids-Paper-Statements:thm:zsx-ax-Neg-at-0}{%
\isakeywordONE{thm}\isamarkupfalse%
\ zsx{\isacharunderscore}{\kern0pt}ax{\isacharunderscore}{\kern0pt}Neg{\isacharunderscore}{\kern0pt}at%
\isanewline%
}%
\SNIP{Hybrids-Paper-Statements:thm:zsx-ax-Neg-at-1}{%
\isa{\isaconst{sgk{\isachardot}{\kern0pt}gzf{\isacharunderscore}{\kern0pt}ent}\ \isafree{gp}\ {\isasymemptyset}\ \isaconst{sgk{\isachardot}{\kern0pt}kst{\isachardot}{\kern0pt}satx{\isacharunderscore}{\kern0pt}axNeg}}%
}%
\SNIP{Hybrids-Paper-Statements:thm:zsx-ax-Or-at-0}{%
\isakeywordONE{thm}\isamarkupfalse%
\ zsx{\isacharunderscore}{\kern0pt}ax{\isacharunderscore}{\kern0pt}Or{\isacharunderscore}{\kern0pt}at%
\isanewline%
}%
\SNIP{Hybrids-Paper-Statements:thm:zsx-ax-Or-at-1}{%
\isa{\isaconst{sgk{\isachardot}{\kern0pt}gzf{\isacharunderscore}{\kern0pt}ent}\ \isafree{gp}\ {\isasymemptyset}\ \isaconst{sgk{\isachardot}{\kern0pt}kst{\isachardot}{\kern0pt}satx{\isacharunderscore}{\kern0pt}axOr}}%
}%
\SNIP{Hybrids-Paper-Statements:thm:zsx-ax-All-at-0}{%
\isakeywordONE{thm}\isamarkupfalse%
\ zsx{\isacharunderscore}{\kern0pt}ax{\isacharunderscore}{\kern0pt}All{\isacharunderscore}{\kern0pt}at%
\isanewline%
}%
\SNIP{Hybrids-Paper-Statements:thm:zsx-ax-All-at-1}{%
\isa{\isaconst{sgk{\isachardot}{\kern0pt}gzf{\isacharunderscore}{\kern0pt}ent}\ \isafree{gp}\ {\isasymemptyset}\ \isaconst{sgk{\isachardot}{\kern0pt}kst{\isachardot}{\kern0pt}satx{\isacharunderscore}{\kern0pt}axAll}}%
}%
\SNIP{Hybrids-Paper-Statements:thm:zsx-ax-Tarski-at-0}{%
\isakeywordONE{thm}\isamarkupfalse%
\ zsx{\isacharunderscore}{\kern0pt}ax{\isacharunderscore}{\kern0pt}Tarski{\isacharunderscore}{\kern0pt}at%
\isanewline%
}%
\SNIP{Hybrids-Paper-Statements:thm:zsx-ax-Tarski-at-1}{%
\isa{\isaconst{sgk{\isachardot}{\kern0pt}gzf{\isacharunderscore}{\kern0pt}ent}\ \isafree{gp}\ {\isasymemptyset}\ \isaconst{sgk{\isachardot}{\kern0pt}satx{\isacharunderscore}{\kern0pt}axTarski}}%
}%
\SNIP{Hybrids-Paper-Statements:context:gmk-host-0}{%
\isakeywordONE{context}\isamarkupfalse%
\ gmk{\isacharunderscore}{\kern0pt}host%
}%
\SNIP{Hybrids-Paper-Statements:thm:adm-sub-0}{%
\isakeywordONE{thm}\isamarkupfalse%
\ adm{\isacharunderscore}{\kern0pt}sub%
\isanewline%
}%
\SNIP{Hybrids-Paper-Statements:thm:adm-sub-1}{%
\isa{\isafree{adm}\ {\isacharparenleft}{\kern0pt}\isaconst{gms{\isacharunderscore}{\kern0pt}subT}\ \isavar{{\isasymsigma}}\ \isavar{X}{\isacharparenright}{\kern0pt}\ {\isacharequal}{\kern0pt}\ \isafree{adm}\ \isavar{X}}%
}%
\SNIP{Hybrids-Paper-Statements:thm:adm-dec-0}{%
\isakeywordONE{thm}\isamarkupfalse%
\ adm{\isacharunderscore}{\kern0pt}dec%
\isanewline%
}%
\SNIP{Hybrids-Paper-Statements:thm:adm-dec-1}{%
\isa{{\isasymlbrakk}\isafree{adm}\ \isavar{X}{\isacharsemicolon}{\kern0pt}\ \isaconst{wfc}\ \isavar{{\isasymGamma}}{\isacharsemicolon}{\kern0pt}\ {\isasymforall}\isabound{e}{\isasymin}\isaconst{set}\ \isavar{{\isasymrho}}{\isachardot}{\kern0pt}\ \isavar{{\isasymGamma}}\ {\isasymturnstile}\ \isabound{e}\ \isactrlbold N{\isacharsemicolon}{\kern0pt}\ \isavar{{\isasymGamma}}\ {\isasymturnstile}\ \isavar{x}\ \isactrlbold N{\isacharsemicolon}{\kern0pt}\ \isavar{{\isasymGamma}}\ {\isasymturnstile}\ \isavar{x{\isacharprime}{\kern0pt}}\ \isactrlbold N{\isacharsemicolon}{\kern0pt}\ \isavar{{\isasymGamma}}\ {\isasymturnstile}\ \isavar{w}\ \isactrlbold N{\isasymrbrakk}\ {\isasymLongrightarrow}\ \isavar{{\isasymGamma}}\ {\isasymturnstile}\ \isaconst{gmk{\isacharunderscore}{\kern0pt}hyp}\ \isavar{X}\ \isavar{{\isasymtau}}\ \isavar{{\isasymrho}}\ \isavar{x}\ \isavar{x{\isacharprime}{\kern0pt}}\ \isavar{w}\ \isactrlbold B}%
}%
\SNIP{Hybrids-Paper-Statements:context:gma-host-0}{%
\isakeywordONE{context}\isamarkupfalse%
\ gma{\isacharunderscore}{\kern0pt}host%
}%
\SNIP{Hybrids-Paper-Statements:thm:gma-per-B-0}{%
\isakeywordONE{thm}\isamarkupfalse%
\ gma{\isacharunderscore}{\kern0pt}per{\isacharunderscore}{\kern0pt}B%
\isanewline%
}%
\SNIP{Hybrids-Paper-Statements:thm:gma-per-B-1}{%
\isa{{\isasymlbrakk}\isaconst{gmk{\isacharunderscore}{\kern0pt}envN}\ \isavar{{\isasymGamma}}\ \isavar{{\isasymrho}}{\isacharsemicolon}{\kern0pt}\ \isavar{{\isasymGamma}}\ {\isasymturnstile}\ \isavar{z}\ \isactrlbold N{\isacharsemicolon}{\kern0pt}\ \isavar{{\isasymGamma}}\ {\isasymturnstile}\ \isavar{z{\isacharprime}{\kern0pt}}\ \isactrlbold N{\isasymrbrakk}\ {\isasymLongrightarrow}\ \isavar{{\isasymGamma}}\ {\isasymturnstile}\ \isaconst{gmk{\isacharunderscore}{\kern0pt}per}\ \isavar{X}\ \isavar{{\isasymtau}}\ \isavar{{\isasymrho}}\ \isavar{z}\ \isavar{z{\isacharprime}{\kern0pt}}\ \isactrlbold B}%
}%
\SNIP{Hybrids-Paper-Statements:thm:gma-host-top-0}{%
\isakeywordONE{thm}\isamarkupfalse%
\ gma{\isacharunderscore}{\kern0pt}host{\isacharunderscore}{\kern0pt}top%
\isanewline%
}%
\SNIP{Hybrids-Paper-Statements:thm:gma-host-top-1}{%
\isa{\isaconst{gmk{\isacharunderscore}{\kern0pt}host}\ {\isacharparenleft}{\kern0pt}{\isasymturnstile}{\isacharparenright}{\kern0pt}\ {\isacharparenleft}{\kern0pt}{\isasymlambda}{\isacharunderscore}{\kern0pt}{\isachardot}{\kern0pt}\ \isaconst{True}{\isacharparenright}{\kern0pt}}%
}%
\SNIP{Hybrids-Paper-Statements:thm:gma-soundT-0}{%
\isakeywordONE{thm}\isamarkupfalse%
\ gma{\isacharunderscore}{\kern0pt}soundT%
\isanewline%
}%
\SNIP{Hybrids-Paper-Statements:thm:gma-soundT-1}{%
\isa{{\isasymlbrakk}\isaconst{gml{\isacharunderscore}{\kern0pt}der}\ \isavar{J}{\isacharsemicolon}{\kern0pt}\ \isaconst{gms{\isacharunderscore}{\kern0pt}gml{\isacharunderscore}{\kern0pt}vctx}\ {\isacharparenleft}{\kern0pt}\isaconst{gms{\isacharunderscore}{\kern0pt}gml{\isacharunderscore}{\kern0pt}ctx}\ \isavar{J}{\isacharparenright}{\kern0pt}{\isasymrbrakk}\ {\isasymLongrightarrow}\ \isaconst{gmkA{\isachardot}{\kern0pt}gmk{\isacharunderscore}{\kern0pt}holds}\ \isavar{J}}%
}%
\SNIP{Hybrids-Paper-Statements:thm:gma-total-N-0}{%
\isakeywordONE{thm}\isamarkupfalse%
\ gma{\isacharunderscore}{\kern0pt}total{\isacharunderscore}{\kern0pt}N%
\isanewline%
}%
\SNIP{Hybrids-Paper-Statements:thm:gma-total-N-1}{%
\isa{\isaconst{gml{\isacharunderscore}{\kern0pt}der}\ {\isacharparenleft}{\kern0pt}\isaconst{JEl}\ {\isacharbrackleft}{\kern0pt}{\isacharbrackright}{\kern0pt}\ \isavar{c}\ \isaconst{gmlNat}{\isacharparenright}{\kern0pt}\ {\isasymLongrightarrow}\ {\isasymemptyset}\ {\isasymturnstile}\ \isaconst{rga{\isachardot}{\kern0pt}dper}\ \isaconst{DN}\ {\isacharparenleft}{\kern0pt}\isaconst{rga{\isachardot}{\kern0pt}gmkC}\ {\isacharparenleft}{\kern0pt}\isaconst{gms{\isacharunderscore}{\kern0pt}erO}\ \isavar{c}{\isacharparenright}{\kern0pt}\ {\isacharbrackleft}{\kern0pt}{\isacharbrackright}{\kern0pt}{\isacharparenright}{\kern0pt}\ {\isacharparenleft}{\kern0pt}\isaconst{rga{\isachardot}{\kern0pt}gmkC}\ {\isacharparenleft}{\kern0pt}\isaconst{gms{\isacharunderscore}{\kern0pt}erO}\ \isavar{c}{\isacharparenright}{\kern0pt}\ {\isacharbrackleft}{\kern0pt}{\isacharbrackright}{\kern0pt}{\isacharparenright}{\kern0pt}}%
}%
\SNIP{Hybrids-Paper-Statements:context:gma-omhost-0}{%
\isakeywordONE{context}\isamarkupfalse%
\ gma{\isacharunderscore}{\kern0pt}omhost%
}%
\SNIP{Hybrids-Paper-Statements:thm:gma-om-0}{%
\isakeywordONE{thm}\isamarkupfalse%
\ gma{\isacharunderscore}{\kern0pt}om%
\isanewline%
}%
\SNIP{Hybrids-Paper-Statements:thm:gma-om-1}{%
\isa{{\isasymemptyset}\ {\isasymturnstile}\ \isavar{c}\ {\isasymLongrightarrow}\ \isaconst{rga{\isachardot}{\kern0pt}omv}\ \isavar{c}\ {\isasymlbrace}\isaconst{True}{\isasymrbrace}}%
}%
\SNIP{Hybrids-Paper-Statements:thm:gma-val-unique-0}{%
\isakeywordONE{thm}\isamarkupfalse%
\ gma{\isacharunderscore}{\kern0pt}val{\isacharunderscore}{\kern0pt}unique%
\isanewline%
}%
\SNIP{Hybrids-Paper-Statements:thm:gma-val-unique-1}{%
\isa{{\isasymlbrakk}{\isasymemptyset}\ {\isasymturnstile}\ \isavar{c}\ \isactrlbold N{\isacharsemicolon}{\kern0pt}\ {\isasymemptyset}\ {\isasymturnstile}\ \isaconst{rga{\isachardot}{\kern0pt}cmVal}\ \isavar{c}\ {\isacharparenleft}{\kern0pt}\isactrlbold n\isavar{a}{\isacharparenright}{\kern0pt}{\isacharsemicolon}{\kern0pt}\ {\isasymemptyset}\ {\isasymturnstile}\ \isaconst{rga{\isachardot}{\kern0pt}cmVal}\ \isavar{c}\ {\isacharparenleft}{\kern0pt}\isactrlbold n\isavar{b}{\isacharparenright}{\kern0pt}{\isasymrbrakk}\ {\isasymLongrightarrow}\ \isavar{a}\ {\isacharequal}{\kern0pt}\ \isavar{b}}%
}%
\SNIP{Hybrids-Paper-Statements:thm:gma-codeval-N-0}{%
\isakeywordONE{thm}\isamarkupfalse%
\ gma{\isacharunderscore}{\kern0pt}codeval{\isacharunderscore}{\kern0pt}N%
\isanewline%
}%
\SNIP{Hybrids-Paper-Statements:thm:gma-codeval-N-1}{%
\isa{\isaconst{gml{\isacharunderscore}{\kern0pt}der}\ {\isacharparenleft}{\kern0pt}\isaconst{JEl}\ {\isacharbrackleft}{\kern0pt}{\isacharbrackright}{\kern0pt}\ \isavar{c}\ \isaconst{gmlNat}{\isacharparenright}{\kern0pt}\ {\isasymLongrightarrow}\ {\isasymexists}{\isacharbang}{\kern0pt}\isabound{n}{\isachardot}{\kern0pt}\ {\isasymemptyset}\ {\isasymturnstile}\ \isaconst{rga{\isachardot}{\kern0pt}cmVal}\ {\isacharparenleft}{\kern0pt}\isaconst{rga{\isachardot}{\kern0pt}gmkC}\ {\isacharparenleft}{\kern0pt}\isaconst{gms{\isacharunderscore}{\kern0pt}erO}\ \isavar{c}{\isacharparenright}{\kern0pt}\ {\isacharbrackleft}{\kern0pt}{\isacharbrackright}{\kern0pt}{\isacharparenright}{\kern0pt}\ {\isacharparenleft}{\kern0pt}\isactrlbold n\isabound{n}{\isacharparenright}{\kern0pt}}%
}%
\SNIP{Hybrids-Paper-Statements:thm:gma-codeval-fun-0}{%
\isakeywordONE{thm}\isamarkupfalse%
\ gma{\isacharunderscore}{\kern0pt}codeval{\isacharunderscore}{\kern0pt}fun%
\isanewline%
}%
\SNIP{Hybrids-Paper-Statements:thm:gma-codeval-fun-1}{%
\isa{\isaconst{gml{\isacharunderscore}{\kern0pt}der}\ {\isacharparenleft}{\kern0pt}\isaconst{JEl}\ {\isacharbrackleft}{\kern0pt}{\isacharbrackright}{\kern0pt}\ \isavar{f}\ \isaconst{gpg{\isacharunderscore}{\kern0pt}ctl{\isacharunderscore}{\kern0pt}PiNN}{\isacharparenright}{\kern0pt}\ {\isasymLongrightarrow}\ {\isasymexists}{\isacharbang}{\kern0pt}\isabound{n}{\isachardot}{\kern0pt}\ {\isasymemptyset}\ {\isasymturnstile}\ \isaconst{rga{\isachardot}{\kern0pt}cmVal}\ {\isacharparenleft}{\kern0pt}\isaconst{rga{\isachardot}{\kern0pt}cmApp}\ {\isacharparenleft}{\kern0pt}\isaconst{rga{\isachardot}{\kern0pt}gmkC}\ {\isacharparenleft}{\kern0pt}\isaconst{gms{\isacharunderscore}{\kern0pt}erO}\ \isavar{f}{\isacharparenright}{\kern0pt}\ {\isacharbrackleft}{\kern0pt}{\isacharbrackright}{\kern0pt}{\isacharparenright}{\kern0pt}\ {\isacharparenleft}{\kern0pt}\isaconst{rga{\isachardot}{\kern0pt}cmNum}\ {\isacharparenleft}{\kern0pt}\isactrlbold n\isavar{m}{\isacharparenright}{\kern0pt}{\isacharparenright}{\kern0pt}{\isacharparenright}{\kern0pt}\ {\isacharparenleft}{\kern0pt}\isactrlbold n\isabound{n}{\isacharparenright}{\kern0pt}}%
}%
\SNIP{Hybrids-Paper-Statements:thm:gma-consistent-0}{%
\isakeywordONE{thm}\isamarkupfalse%
\ gma{\isacharunderscore}{\kern0pt}consistent%
\isanewline%
}%
\SNIP{Hybrids-Paper-Statements:thm:gma-consistent-1}{%
\isa{{\isasymnot}\ \isaconst{gml{\isacharunderscore}{\kern0pt}der}\ {\isacharparenleft}{\kern0pt}\isaconst{JEl}\ {\isacharbrackleft}{\kern0pt}{\isacharbrackright}{\kern0pt}\ \isavar{c}\ {\isacharparenleft}{\kern0pt}\isaconst{gmlFin}\ {\isadigit{0}}{\isacharparenright}{\kern0pt}{\isacharparenright}{\kern0pt}\isasep\isanewline%
}%
\SNIP{Hybrids-Paper-Statements:thm:gma-consistent-2}{%
{\isasymnot}\ \isaconst{gml{\isacharunderscore}{\kern0pt}der}\ {\isacharparenleft}{\kern0pt}\isaconst{JElEq}\ {\isacharbrackleft}{\kern0pt}{\isacharbrackright}{\kern0pt}\ \isaconst{gmlZero}\ {\isacharparenleft}{\kern0pt}\isaconst{gmlSuc}\ \isaconst{gmlZero}{\isacharparenright}{\kern0pt}\ \isaconst{gmlNat}{\isacharparenright}{\kern0pt}}%
}%
\SNIP{Hybrids-Paper-Statements:thm:gpg-codeval-N-rga-0}{%
\isakeywordONE{thm}\isamarkupfalse%
\ gpg{\isacharunderscore}{\kern0pt}codeval{\isacharunderscore}{\kern0pt}N{\isacharunderscore}{\kern0pt}rga%
\isanewline%
}%
\SNIP{Hybrids-Paper-Statements:thm:gpg-codeval-N-rga-1}{%
\isa{\isaconst{gml{\isacharunderscore}{\kern0pt}der}\ {\isacharparenleft}{\kern0pt}\isaconst{JEl}\ {\isacharbrackleft}{\kern0pt}{\isacharbrackright}{\kern0pt}\ \isavar{c}\ \isaconst{gmlNat}{\isacharparenright}{\kern0pt}\ {\isasymLongrightarrow}\ {\isasymexists}{\isacharbang}{\kern0pt}\isabound{n}{\isachardot}{\kern0pt}\ \isaconst{prf{\isacharunderscore}{\kern0pt}derives{\isachardot}{\kern0pt}entails}\ \isaconst{rga{\isachardot}{\kern0pt}derives}\ {\isasymemptyset}\ {\isacharparenleft}{\kern0pt}\isaconst{rga{\isachardot}{\kern0pt}cmVal}\ {\isacharparenleft}{\kern0pt}\isaconst{rga{\isachardot}{\kern0pt}gmkC}\ {\isacharparenleft}{\kern0pt}\isaconst{gms{\isacharunderscore}{\kern0pt}erO}\ \isavar{c}{\isacharparenright}{\kern0pt}\ {\isacharbrackleft}{\kern0pt}{\isacharbrackright}{\kern0pt}{\isacharparenright}{\kern0pt}\ {\isacharparenleft}{\kern0pt}\isactrlbold n\isabound{n}{\isacharparenright}{\kern0pt}{\isacharparenright}{\kern0pt}}%
}%
\SNIP{Hybrids-Paper-Statements:thm:gpg-ctl-T-codeval-0}{%
\isakeywordONE{thm}\isamarkupfalse%
\ gpg{\isacharunderscore}{\kern0pt}ctl{\isacharunderscore}{\kern0pt}T{\isacharunderscore}{\kern0pt}codeval%
\isanewline%
}%
\SNIP{Hybrids-Paper-Statements:thm:gpg-ctl-T-codeval-1}{%
\isa{{\isacharparenleft}{\kern0pt}THE\ \isabound{n}{\isachardot}{\kern0pt}\ {\isasymemptyset}\ {\isasymturnstile}\ \isaconst{rga{\isachardot}{\kern0pt}cmVal}\ {\isacharparenleft}{\kern0pt}\isaconst{rga{\isachardot}{\kern0pt}gmkC}\ {\isacharparenleft}{\kern0pt}\isaconst{gms{\isacharunderscore}{\kern0pt}erO}\ \isaconst{gpg{\isacharunderscore}{\kern0pt}ctl{\isacharunderscore}{\kern0pt}T}{\isacharparenright}{\kern0pt}\ {\isacharbrackleft}{\kern0pt}{\isacharbrackright}{\kern0pt}{\isacharparenright}{\kern0pt}\ {\isacharparenleft}{\kern0pt}\isactrlbold n\isabound{n}{\isacharparenright}{\kern0pt}{\isacharparenright}{\kern0pt}\ {\isacharequal}{\kern0pt}\ {\isadigit{2}}}%
}%
\SNIP{Hybrids-Paper-Statements:thm:gpg-ctl-refute-PiF-0}{%
\isakeywordONE{thm}\isamarkupfalse%
\ gpg{\isacharunderscore}{\kern0pt}ctl{\isacharunderscore}{\kern0pt}refute{\isacharunderscore}{\kern0pt}PiF%
\isanewline%
}%
\SNIP{Hybrids-Paper-Statements:thm:gpg-ctl-refute-PiF-1}{%
\isa{{\isasymnot}\ {\isasymemptyset}\ {\isasymturnstile}\ \isaconst{gmk{\isacharunderscore}{\kern0pt}per}\ {\isacharparenleft}{\kern0pt}\isaconst{gmsPi}\ {\isacharparenleft}{\kern0pt}\isaconst{gmsPi}\ \isaconst{gmsNat}\ \isaconst{gmsNat}{\isacharparenright}{\kern0pt}\ \isaconst{gmsNat}{\isacharparenright}{\kern0pt}\ \isaconst{gmsV}\ {\isacharbrackleft}{\kern0pt}{\isacharbrackright}{\kern0pt}\ {\isacharparenleft}{\kern0pt}\isaconst{rga{\isachardot}{\kern0pt}gmkC}\ {\isacharparenleft}{\kern0pt}\isaconst{gms{\isacharunderscore}{\kern0pt}erO}\ \isaconst{gma{\isacharunderscore}{\kern0pt}ex{\isacharunderscore}{\kern0pt}A{\isadigit{0}}}{\isacharparenright}{\kern0pt}\ {\isacharbrackleft}{\kern0pt}{\isacharbrackright}{\kern0pt}{\isacharparenright}{\kern0pt}\ {\isacharparenleft}{\kern0pt}\isaconst{rga{\isachardot}{\kern0pt}gmkC}\ {\isacharparenleft}{\kern0pt}\isaconst{gms{\isacharunderscore}{\kern0pt}erO}\ \isaconst{gpg{\isacharunderscore}{\kern0pt}ctl{\isacharunderscore}{\kern0pt}A{\isadigit{1}}}{\isacharparenright}{\kern0pt}\ {\isacharbrackleft}{\kern0pt}{\isacharbrackright}{\kern0pt}{\isacharparenright}{\kern0pt}}%
}%
\SNIP{Hybrids-Paper-Statements:thm:gpg-codeval-fun-rga-0}{%
\isakeywordONE{thm}\isamarkupfalse%
\ gpg{\isacharunderscore}{\kern0pt}codeval{\isacharunderscore}{\kern0pt}fun{\isacharunderscore}{\kern0pt}rga%
\isanewline%
}%
\SNIP{Hybrids-Paper-Statements:thm:gpg-codeval-fun-rga-1}{%
\isa{\isaconst{gml{\isacharunderscore}{\kern0pt}der}\ {\isacharparenleft}{\kern0pt}\isaconst{JEl}\ {\isacharbrackleft}{\kern0pt}{\isacharbrackright}{\kern0pt}\ \isavar{f}\ \isaconst{gpg{\isacharunderscore}{\kern0pt}ctl{\isacharunderscore}{\kern0pt}PiNN}{\isacharparenright}{\kern0pt}\ {\isasymLongrightarrow}\ {\isasymexists}{\isacharbang}{\kern0pt}\isabound{n}{\isachardot}{\kern0pt}\ \isaconst{prf{\isacharunderscore}{\kern0pt}derives{\isachardot}{\kern0pt}entails}\ \isaconst{rga{\isachardot}{\kern0pt}derives}\ {\isasymemptyset}\ {\isacharparenleft}{\kern0pt}\isaconst{rga{\isachardot}{\kern0pt}cmVal}\ {\isacharparenleft}{\kern0pt}\isaconst{rga{\isachardot}{\kern0pt}cmApp}\ {\isacharparenleft}{\kern0pt}\isaconst{rga{\isachardot}{\kern0pt}gmkC}\ {\isacharparenleft}{\kern0pt}\isaconst{gms{\isacharunderscore}{\kern0pt}erO}\ \isavar{f}{\isacharparenright}{\kern0pt}\ {\isacharbrackleft}{\kern0pt}{\isacharbrackright}{\kern0pt}{\isacharparenright}{\kern0pt}\ {\isacharparenleft}{\kern0pt}\isaconst{rga{\isachardot}{\kern0pt}cmNum}\ {\isacharparenleft}{\kern0pt}\isactrlbold n\isavar{m}{\isacharparenright}{\kern0pt}{\isacharparenright}{\kern0pt}{\isacharparenright}{\kern0pt}\ {\isacharparenleft}{\kern0pt}\isactrlbold n\isabound{n}{\isacharparenright}{\kern0pt}{\isacharparenright}{\kern0pt}}%
}%
\SNIP{Hybrids-Paper-Statements:thm:gma-ex-app-one-0}{%
\isakeywordONE{thm}\isamarkupfalse%
\ gma{\isacharunderscore}{\kern0pt}ex{\isacharunderscore}{\kern0pt}app{\isacharunderscore}{\kern0pt}one%
\isanewline%
}%
\SNIP{Hybrids-Paper-Statements:thm:gma-ex-app-one-1}{%
\isa{{\isacharparenleft}{\kern0pt}{\isasymemptyset}\ {\isasymturnstile}\ \isaconst{rga{\isachardot}{\kern0pt}cmVal}\ {\isacharparenleft}{\kern0pt}\isaconst{rga{\isachardot}{\kern0pt}gmkC}\ {\isacharparenleft}{\kern0pt}\isaconst{gms{\isacharunderscore}{\kern0pt}erO}\ {\isacharparenleft}{\kern0pt}\isaconst{gmlApp}\ \isaconst{gma{\isacharunderscore}{\kern0pt}ex{\isacharunderscore}{\kern0pt}A{\isadigit{0}}}\ \isaconst{gma{\isacharunderscore}{\kern0pt}ex{\isacharunderscore}{\kern0pt}sc}{\isacharparenright}{\kern0pt}{\isacharparenright}{\kern0pt}\ {\isacharbrackleft}{\kern0pt}{\isacharbrackright}{\kern0pt}{\isacharparenright}{\kern0pt}\ {\isacharparenleft}{\kern0pt}\isactrlbold n\isavar{n}{\isacharparenright}{\kern0pt}{\isacharparenright}{\kern0pt}\ {\isacharequal}{\kern0pt}\ {\isacharparenleft}{\kern0pt}\isavar{n}\ {\isacharequal}{\kern0pt}\ {\isadigit{1}}{\isacharparenright}{\kern0pt}}%
}%
\SNIP{Hybrids-Paper-Statements:context:gcalc-0}{%
\isakeywordONE{context}\isamarkupfalse%
\ gcalc%
}%
\SNIP{Hybrids-Paper-Statements:thm:gpg-pib-hf-0}{%
\isakeywordONE{thm}\isamarkupfalse%
\ gpg{\isacharunderscore}{\kern0pt}pib{\isacharunderscore}{\kern0pt}hf%
\isanewline%
}%
\SNIP{Hybrids-Paper-Statements:thm:gpg-pib-hf-1}{%
\isa{\isaconst{gml{\isacharunderscore}{\kern0pt}pib}\ \isaconst{trmNat}\ {\isacharparenleft}{\kern0pt}\isactrlbold {\isacharequal}{\kern0pt}{\isacharparenright}{\kern0pt}\ \isaconst{rga{\isachardot}{\kern0pt}hfMem}\ {\isacharparenleft}{\kern0pt}{\isacharparenleft}{\kern0pt}\isactrlbold {\isasymcdot}{\isacharparenright}{\kern0pt}\ \isactrlbold A{\isacharparenright}{\kern0pt}\ \isaconst{wft}\ \isaconst{hstep}\ {\isacharparenleft}{\kern0pt}{\isasymturnstile}{\isacharparenright}{\kern0pt}\ \isactrlbold {\isadigit{0}}\ \isaconst{rga{\isachardot}{\kern0pt}hfPair}\ \isaconst{rga{\isachardot}{\kern0pt}hfUni}\ \isaconst{rga{\isachardot}{\kern0pt}hfPow}\ \isaconst{rga{\isachardot}{\kern0pt}hfSep}\ \isaconst{rga{\isachardot}{\kern0pt}hfRep}}%
}%
\SNIP{Hybrids-Paper-Statements:thm:gpg-fin-El-hf-0}{%
\isakeywordONE{thm}\isamarkupfalse%
\ gpg{\isacharunderscore}{\kern0pt}fin{\isacharunderscore}{\kern0pt}El{\isacharunderscore}{\kern0pt}hf%
\isanewline%
}%
\SNIP{Hybrids-Paper-Statements:thm:gpg-fin-El-hf-1}{%
\isa{\isaconst{gml{\isacharunderscore}{\kern0pt}der{\isacharunderscore}{\kern0pt}fin}\ {\isacharparenleft}{\kern0pt}\isaconst{JEl}\ {\isacharbrackleft}{\kern0pt}{\isacharbrackright}{\kern0pt}\ \isavar{a}\ \isavar{A}{\isacharparenright}{\kern0pt}\ {\isasymLongrightarrow}\ {\isasymemptyset}\ {\isasymturnstile}\ \isaconst{gpgH{\isachardot}{\kern0pt}gmlUFI{\isachardot}{\kern0pt}gml{\isacharunderscore}{\kern0pt}tT}\ \isavar{A}\ \isactrlbold N\isasep\isanewline%
}%
\SNIP{Hybrids-Paper-Statements:thm:gpg-fin-El-hf-2}{%
\isaconst{gml{\isacharunderscore}{\kern0pt}der{\isacharunderscore}{\kern0pt}fin}\ {\isacharparenleft}{\kern0pt}\isaconst{JEl}\ {\isacharbrackleft}{\kern0pt}{\isacharbrackright}{\kern0pt}\ \isavar{a}\ \isavar{A}{\isacharparenright}{\kern0pt}\ {\isasymLongrightarrow}\ {\isasymemptyset}\ {\isasymturnstile}\ \isaconst{rga{\isachardot}{\kern0pt}hfMem}\ {\isacharparenleft}{\kern0pt}\isaconst{gpgH{\isachardot}{\kern0pt}gmlUFI{\isachardot}{\kern0pt}gml{\isacharunderscore}{\kern0pt}tO}\ \isavar{a}{\isacharparenright}{\kern0pt}\ {\isacharparenleft}{\kern0pt}\isaconst{gpgH{\isachardot}{\kern0pt}gmlUFI{\isachardot}{\kern0pt}gml{\isacharunderscore}{\kern0pt}tT}\ \isavar{A}{\isacharparenright}{\kern0pt}}%
}%
\SNIP{Hybrids-Paper-Statements:thm:gpg-fin-ElEq-hf-0}{%
\isakeywordONE{thm}\isamarkupfalse%
\ gpg{\isacharunderscore}{\kern0pt}fin{\isacharunderscore}{\kern0pt}ElEq{\isacharunderscore}{\kern0pt}hf%
\isanewline%
}%
\SNIP{Hybrids-Paper-Statements:thm:gpg-fin-ElEq-hf-1}{%
\isa{\isaconst{gml{\isacharunderscore}{\kern0pt}der{\isacharunderscore}{\kern0pt}fin}\ {\isacharparenleft}{\kern0pt}\isaconst{JElEq}\ {\isacharbrackleft}{\kern0pt}{\isacharbrackright}{\kern0pt}\ \isavar{a}\ \isavar{b}\ \isavar{A}{\isacharparenright}{\kern0pt}\ {\isasymLongrightarrow}\ {\isasymemptyset}\ {\isasymturnstile}\ \isaconst{gpgH{\isachardot}{\kern0pt}gmlUFI{\isachardot}{\kern0pt}gml{\isacharunderscore}{\kern0pt}tO}\ \isavar{a}\ \isactrlbold {\isacharequal}{\kern0pt}\ \isaconst{gpgH{\isachardot}{\kern0pt}gmlUFI{\isachardot}{\kern0pt}gml{\isacharunderscore}{\kern0pt}tO}\ \isavar{b}}%
}%
\SNIP{Hybrids-Paper-Statements:thm:gpg-fin-neq-hf-0}{%
\isakeywordONE{thm}\isamarkupfalse%
\ gpg{\isacharunderscore}{\kern0pt}fin{\isacharunderscore}{\kern0pt}neq{\isacharunderscore}{\kern0pt}hf%
\isanewline%
}%
\SNIP{Hybrids-Paper-Statements:thm:gpg-fin-neq-hf-1}{%
\isa{\isaconst{gml{\isacharunderscore}{\kern0pt}der{\isacharunderscore}{\kern0pt}fin}\ {\isacharparenleft}{\kern0pt}\isaconst{JElEq}\ {\isacharbrackleft}{\kern0pt}{\isacharbrackright}{\kern0pt}\ {\isacharparenleft}{\kern0pt}\isaconst{gmlFinEl}\ {\isadigit{2}}\ {\isadigit{0}}{\isacharparenright}{\kern0pt}\ {\isacharparenleft}{\kern0pt}\isaconst{gmlFinEl}\ {\isadigit{2}}\ {\isadigit{1}}{\isacharparenright}{\kern0pt}\ {\isacharparenleft}{\kern0pt}\isaconst{gmlFin}\ {\isadigit{2}}{\isacharparenright}{\kern0pt}{\isacharparenright}{\kern0pt}\ {\isasymLongrightarrow}\ {\isasymemptyset}\ {\isasymturnstile}\ \isactrlbold {\isadigit{0}}\ \isactrlbold {\isacharequal}{\kern0pt}\ \isactrlbold {\isadigit{1}}}%
}%
\SNIP{Hybrids-Paper-Statements:thm:gpg-rimp-core-imp-0}{%
\isakeywordONE{thm}\isamarkupfalse%
\ gpg{\isacharunderscore}{\kern0pt}rimp{\isacharunderscore}{\kern0pt}core{\isacharunderscore}{\kern0pt}imp%
\isanewline%
}%
\SNIP{Hybrids-Paper-Statements:thm:gpg-rimp-core-imp-1}{%
\isa{\isaconst{gpg{\isacharunderscore}{\kern0pt}rimp{\isacharunderscore}{\kern0pt}core}\ {\isacharparenleft}{\kern0pt}{\isasymturnstile}{\isacharparenright}{\kern0pt}\ {\isacharparenleft}{\kern0pt}\isactrlbold {\isasymlongrightarrow}{\isacharparenright}{\kern0pt}}%
}%
\SNIP{Hybrids-Paper-Statements:thm:gpg-hf-interp-0}{%
\isakeywordONE{thm}\isamarkupfalse%
\ gpg{\isacharunderscore}{\kern0pt}hf{\isacharunderscore}{\kern0pt}interp%
\isanewline%
}%
\SNIP{Hybrids-Paper-Statements:thm:gpg-hf-interp-1}{%
\isa{{\isasymlbrakk}\isaconst{gzf{\isacharunderscore}{\kern0pt}le}\ \isavar{gp}\ {\isacharbraceleft}{\kern0pt}\isaconst{PNind}{\isacharcomma}{\kern0pt}\ \isaconst{PFound}{\isacharbraceright}{\kern0pt}{\isacharsemicolon}{\kern0pt}\ \isaconst{gzf{\isacharunderscore}{\kern0pt}ent}\ \isavar{gp}\ \isavar{{\isasymGamma}}\ \isavar{c}{\isasymrbrakk}\ {\isasymLongrightarrow}\ \isaconst{gpg{\isacharunderscore}{\kern0pt}hft}\ {\isacharbar}{\kern0pt}{\isacharbackquote}{\kern0pt}{\isacharbar}{\kern0pt}\ \isavar{{\isasymGamma}}\ {\isasymturnstile}\ \isaconst{gpg{\isacharunderscore}{\kern0pt}hft}\ \isavar{c}}%
}%
\SNIP{Hybrids-Paper-Statements:thm:gpg-hf-rel-consistent-0}{%
\isakeywordONE{thm}\isamarkupfalse%
\ gpg{\isacharunderscore}{\kern0pt}hf{\isacharunderscore}{\kern0pt}rel{\isacharunderscore}{\kern0pt}consistent%
\isanewline%
}%
\SNIP{Hybrids-Paper-Statements:thm:gpg-hf-rel-consistent-1}{%
\isa{{\isasymlbrakk}\isaconst{gzf{\isacharunderscore}{\kern0pt}le}\ \isavar{gp}\ {\isacharbraceleft}{\kern0pt}\isaconst{PNind}{\isacharcomma}{\kern0pt}\ \isaconst{PFound}{\isacharbraceright}{\kern0pt}{\isacharsemicolon}{\kern0pt}\ \isaconst{gzf{\isacharunderscore}{\kern0pt}ent}\ \isavar{gp}\ {\isacharbraceleft}{\kern0pt}{\isacharbar}{\kern0pt}{\isacharbar}{\kern0pt}{\isacharbraceright}{\kern0pt}\ {\isacharparenleft}{\kern0pt}\isactrlbold {\isadigit{0}}\ \isactrlbold {\isacharequal}{\kern0pt}\ \isactrlbold {\isadigit{1}}{\isacharparenright}{\kern0pt}{\isasymrbrakk}\ {\isasymLongrightarrow}\ {\isasymemptyset}\ {\isasymturnstile}\ \isactrlbold {\isadigit{0}}\ \isactrlbold {\isacharequal}{\kern0pt}\ \isactrlbold {\isadigit{1}}}%
}%
\SNIP{Hybrids-Paper-Statements:thm:pgf-mem-B-iff-0}{%
\isakeywordONE{thm}\isamarkupfalse%
\ pgf{\isacharunderscore}{\kern0pt}mem{\isacharunderscore}{\kern0pt}B{\isacharunderscore}{\kern0pt}iff%
\isanewline%
}%
\SNIP{Hybrids-Paper-Statements:thm:pgf-mem-B-iff-1}{%
\isa{\isaconst{wfc}\ \isavar{{\isasymGamma}}\ {\isasymLongrightarrow}\ {\isacharparenleft}{\kern0pt}\isavar{{\isasymGamma}}\ {\isasymturnstile}\ \isaconst{rga{\isachardot}{\kern0pt}hcMem}\ \isactrlbold {\isadigit{0}}\ {\isacharparenleft}{\kern0pt}\isaconst{rga{\isachardot}{\kern0pt}pgfC}\ {\isacharparenleft}{\kern0pt}\isactrlbold n\isavar{x}{\isacharparenright}{\kern0pt}{\isacharparenright}{\kern0pt}\ \isactrlbold B{\isacharparenright}{\kern0pt}\ {\isacharequal}{\kern0pt}\ {\isacharparenleft}{\kern0pt}\isavar{{\isasymGamma}}\ {\isasymturnstile}\ \isactrlbold A\ \isactrlbold {\isasymcdot}\ \isaconst{rga{\isachardot}{\kern0pt}ofam}\ \isavar{x}\ \isactrlbold B{\isacharparenright}{\kern0pt}}%
}%
\SNIP{Hybrids-Paper-Statements:thm:pgf2-mem-B-iff-0}{%
\isakeywordONE{thm}\isamarkupfalse%
\ pgf{\isadigit{2}}{\isacharunderscore}{\kern0pt}mem{\isacharunderscore}{\kern0pt}B{\isacharunderscore}{\kern0pt}iff%
\isanewline%
}%
\SNIP{Hybrids-Paper-Statements:thm:pgf2-mem-B-iff-1}{%
\isa{\isaconst{wfc}\ \isavar{{\isasymGamma}}\ {\isasymLongrightarrow}\ {\isacharparenleft}{\kern0pt}\isavar{{\isasymGamma}}\ {\isasymturnstile}\ \isaconst{rga{\isachardot}{\kern0pt}hcMem}\ \isaconst{rga{\isachardot}{\kern0pt}hcEmpty}\ {\isacharparenleft}{\kern0pt}\isaconst{rga{\isachardot}{\kern0pt}pgfC{\isadigit{2}}}\ {\isacharparenleft}{\kern0pt}\isactrlbold n\isavar{x}{\isacharparenright}{\kern0pt}{\isacharparenright}{\kern0pt}\ \isactrlbold B{\isacharparenright}{\kern0pt}\ {\isacharequal}{\kern0pt}\ {\isacharparenleft}{\kern0pt}\isavar{{\isasymGamma}}\ {\isasymturnstile}\ \isactrlbold A\ \isactrlbold {\isasymcdot}\ \isaconst{rga{\isachardot}{\kern0pt}ofam}\ \isavar{x}\ \isactrlbold B{\isacharparenright}{\kern0pt}}%
}%
\SNIP{Hybrids-Paper-Statements:thm:pgf2-in-HC-0}{%
\isakeywordONE{thm}\isamarkupfalse%
\ pgf{\isadigit{2}}{\isacharunderscore}{\kern0pt}in{\isacharunderscore}{\kern0pt}HC%
\isanewline%
}%
\SNIP{Hybrids-Paper-Statements:thm:pgf2-in-HC-1}{%
\isa{\isaconst{wfc}\ \isavar{{\isasymGamma}}\ {\isasymLongrightarrow}\ \isavar{{\isasymGamma}}\ {\isasymturnstile}\ \isaconst{rga{\isachardot}{\kern0pt}trmHC}\ \isactrlbold {\isasymcdot}\ \isaconst{rga{\isachardot}{\kern0pt}pgfC{\isadigit{2}}}\ {\isacharparenleft}{\kern0pt}\isactrlbold n\isavar{x}{\isacharparenright}{\kern0pt}}%
}%
\SNIP{Hybrids-Paper-Statements:thm:pgf2-hcMem-undecided-0}{%
\isakeywordONE{thm}\isamarkupfalse%
\ pgf{\isadigit{2}}{\isacharunderscore}{\kern0pt}hcMem{\isacharunderscore}{\kern0pt}undecided%
\isanewline%
}%
\SNIP{Hybrids-Paper-Statements:thm:pgf2-hcMem-undecided-1}{%
\isa{{\isasymnot}\ {\isasymemptyset}\ {\isasymturnstile}\ \isactrlbold A\ \isactrlbold {\isasymcdot}\ \isaconst{rga{\isachardot}{\kern0pt}ofam}\ \isavar{x}\ \isactrlbold B\ {\isasymLongrightarrow}\ {\isasymnot}\ {\isasymemptyset}\ {\isasymturnstile}\ \isaconst{rga{\isachardot}{\kern0pt}hcMem}\ \isaconst{rga{\isachardot}{\kern0pt}hcEmpty}\ {\isacharparenleft}{\kern0pt}\isaconst{rga{\isachardot}{\kern0pt}pgfC{\isadigit{2}}}\ {\isacharparenleft}{\kern0pt}\isactrlbold n\isavar{x}{\isacharparenright}{\kern0pt}{\isacharparenright}{\kern0pt}\ \isactrlbold B\ {\isasymand}\ {\isasymemptyset}\ {\isasymturnstile}\ \isaconst{rga{\isachardot}{\kern0pt}trmHC}\ \isactrlbold {\isasymcdot}\ \isaconst{rga{\isachardot}{\kern0pt}hcEmpty}\ {\isasymand}\ {\isasymemptyset}\ {\isasymturnstile}\ \isaconst{rga{\isachardot}{\kern0pt}trmHC}\ \isactrlbold {\isasymcdot}\ \isaconst{rga{\isachardot}{\kern0pt}pgfC{\isadigit{2}}}\ {\isacharparenleft}{\kern0pt}\isactrlbold n\isavar{x}{\isacharparenright}{\kern0pt}}%
}%
\SNIP{Hybrids-Paper-Statements:context:gpg-rimp-0}{%
\isakeywordONE{context}\isamarkupfalse%
\ gpg{\isacharunderscore}{\kern0pt}rimp%
}%
\SNIP{Hybrids-Paper-Statements:thm:gpg-curry-0}{%
\isakeywordONE{thm}\isamarkupfalse%
\ gpg{\isacharunderscore}{\kern0pt}curry%
\isanewline%
}%
\SNIP{Hybrids-Paper-Statements:thm:gpg-curry-1}{%
\isa{{\isasymemptyset}\ {\isasymturnstile}\ \isactrlbold {\isadigit{0}}\ \isactrlbold {\isacharequal}{\kern0pt}\ \isactrlbold {\isadigit{1}}}%
}%
\SNIP{Hybrids-Paper-Statements:context:gml-pib-0}{%
\isakeywordONE{context}\isamarkupfalse%
\ gml{\isacharunderscore}{\kern0pt}pib%
}%
\SNIP{Hybrids-Paper-Statements:thm:gpg-sep-eq-dec-0}{%
\isakeywordONE{thm}\isamarkupfalse%
\ gpg{\isacharunderscore}{\kern0pt}sep{\isacharunderscore}{\kern0pt}eq{\isacharunderscore}{\kern0pt}dec%
\isanewline%
}%
\SNIP{Hybrids-Paper-Statements:thm:gpg-sep-eq-dec-1}{%
\isa{{\isasymlbrakk}\isaconst{wfcW}\ \isafree{W}\ \isavar{{\isasymDelta}}{\isacharsemicolon}{\kern0pt}\ \isavar{{\isasymDelta}}\ {\isasymturnstile}\ \isafree{sS}\ \isavar{a}{\isacharsemicolon}{\kern0pt}\ \isafree{W}\ \isavar{f}{\isacharsemicolon}{\kern0pt}\ {\isasymAnd}\isabound{{\isasymDelta}{\isacharprime}{\kern0pt}}\ \isabound{x}{\isachardot}{\kern0pt}\ {\isasymlbrakk}\isaconst{wfcW}\ \isafree{W}\ \isabound{{\isasymDelta}{\isacharprime}{\kern0pt}}{\isacharsemicolon}{\kern0pt}\ {\isasymAnd}\isabound{{\isasymphi}}{\isachardot}{\kern0pt}\ \isavar{{\isasymDelta}}\ {\isasymturnstile}\ \isabound{{\isasymphi}}\ {\isasymLongrightarrow}\ \isabound{{\isasymDelta}{\isacharprime}{\kern0pt}}\ {\isasymturnstile}\ \isabound{{\isasymphi}}{\isacharsemicolon}{\kern0pt}\ \isabound{{\isasymDelta}{\isacharprime}{\kern0pt}}\ {\isasymturnstile}\ \isafree{sS}\ \isabound{x}{\isacharsemicolon}{\kern0pt}\ \isabound{{\isasymDelta}{\isacharprime}{\kern0pt}}\ {\isasymturnstile}\ \isafree{sMem}\ \isabound{x}\ \isavar{a}{\isasymrbrakk}\ {\isasymLongrightarrow}\ \isabound{{\isasymDelta}{\isacharprime}{\kern0pt}}\ {\isasymturnstile}\ \isavar{f}\ \isactrlbold {\isasymcdot}\ \isabound{x}\ \isactrlbold B{\isasymrbrakk}\ {\isasymLongrightarrow}\ \isavar{{\isasymDelta}}\ {\isasymturnstile}\ \isafree{sS}\ {\isacharparenleft}{\kern0pt}\isafree{sSep}\ \isavar{a}\ \isavar{f}{\isacharparenright}{\kern0pt}\isasep\isanewline%
}%
\SNIP{Hybrids-Paper-Statements:thm:gpg-sep-eq-dec-2}{%
{\isasymlbrakk}\isaconst{wfcW}\ \isafree{W}\ \isavar{{\isasymDelta}}{\isacharsemicolon}{\kern0pt}\ \isavar{{\isasymDelta}}\ {\isasymturnstile}\ \isafree{sS}\ \isavar{a}{\isacharsemicolon}{\kern0pt}\ \isafree{W}\ \isavar{f}{\isacharsemicolon}{\kern0pt}\ {\isasymAnd}\isabound{{\isasymDelta}{\isacharprime}{\kern0pt}}\ \isabound{x}{\isachardot}{\kern0pt}\ {\isasymlbrakk}\isaconst{wfcW}\ \isafree{W}\ \isabound{{\isasymDelta}{\isacharprime}{\kern0pt}}{\isacharsemicolon}{\kern0pt}\ {\isasymAnd}\isabound{{\isasymphi}}{\isachardot}{\kern0pt}\ \isavar{{\isasymDelta}}\ {\isasymturnstile}\ \isabound{{\isasymphi}}\ {\isasymLongrightarrow}\ \isabound{{\isasymDelta}{\isacharprime}{\kern0pt}}\ {\isasymturnstile}\ \isabound{{\isasymphi}}{\isacharsemicolon}{\kern0pt}\ \isabound{{\isasymDelta}{\isacharprime}{\kern0pt}}\ {\isasymturnstile}\ \isafree{sS}\ \isabound{x}{\isacharsemicolon}{\kern0pt}\ \isabound{{\isasymDelta}{\isacharprime}{\kern0pt}}\ {\isasymturnstile}\ \isafree{sMem}\ \isabound{x}\ \isavar{a}{\isasymrbrakk}\ {\isasymLongrightarrow}\ \isabound{{\isasymDelta}{\isacharprime}{\kern0pt}}\ {\isasymturnstile}\ \isavar{f}\ \isactrlbold {\isasymcdot}\ \isabound{x}\ \isactrlbold B{\isasymrbrakk}\ {\isasymLongrightarrow}\ \isavar{{\isasymDelta}}\ {\isasymturnstile}\ \isafree{sEq}\ {\isacharparenleft}{\kern0pt}\isafree{sSep}\ \isavar{a}\ \isavar{f}{\isacharparenright}{\kern0pt}\ \isavar{a}\ \isactrlbold B}%
}%
\SNIP{Hybrids-Paper-Statements:thm:gtg-rz-dec-0}{%
\isakeywordONE{thm}\isamarkupfalse%
\ gtg{\isacharunderscore}{\kern0pt}rz{\isacharunderscore}{\kern0pt}dec%
\isanewline%
}%
\SNIP{Hybrids-Paper-Statements:thm:gtg-rz-dec-1}{%
\isa{{\isasymlbrakk}\isaconst{zf{\isacharunderscore}{\kern0pt}syntax{\isachardot}{\kern0pt}zz{\isacharunderscore}{\kern0pt}zwf}\ {\isasymlbrace}\isaconst{roNot}{\isasymrbrace}\ {\isasymlbrace}\isaconst{roOr}{\isasymrbrace}\ {\isasymlbrace}\isaconst{roEq}{\isasymrbrace}\ {\isadigit{1}}{\isadigit{0}}\ {\isadigit{1}}{\isadigit{1}}\ \isavar{{\isasymphi}}{\isacharsemicolon}{\kern0pt}\ \isaconst{wfcW}\ \isafree{W}\ \isavar{{\isasymDelta}}{\isacharsemicolon}{\kern0pt}\ {\isasymAnd}\isabound{i}{\isachardot}{\kern0pt}\ \isaconst{free}\ \isabound{i}\ {\isacharparenleft}{\kern0pt}\isaconst{gtg{\isacharunderscore}{\kern0pt}rz}\ \isavar{k}\ \isavar{{\isasymphi}}{\isacharparenright}{\kern0pt}\ {\isasymLongrightarrow}\ \isavar{{\isasymDelta}}\ {\isasymturnstile}\ \isafree{sS}\ {\isacharparenleft}{\kern0pt}\isavar{{\isasymsigma}}\ \isabound{i}{\isacharparenright}{\kern0pt}{\isasymrbrakk}\ {\isasymLongrightarrow}\ \isavar{{\isasymDelta}}\ {\isasymturnstile}\ \isavar{{\isasymsigma}}\ {\isasymdownharpoonleft}\ \isaconst{gz{\isacharunderscore}{\kern0pt}tr}\ {\isacharparenleft}{\kern0pt}\isaconst{gtg{\isacharunderscore}{\kern0pt}rz}\ \isavar{k}\ \isavar{{\isasymphi}}{\isacharparenright}{\kern0pt}\ \isactrlbold B}%
}%
\SNIP{Hybrids-Paper-Statements:thm:gtg-zd0-abs4-0}{%
\isakeywordONE{thm}\isamarkupfalse%
\ gtg{\isacharunderscore}{\kern0pt}zd{\isadigit{0}}{\isacharunderscore}{\kern0pt}abs{\isadigit{4}}%
\isanewline%
}%
\SNIP{Hybrids-Paper-Statements:thm:gtg-zd0-abs4-1}{%
\isa{{\isasymlbrakk}\isaconst{gtg{\isacharunderscore}{\kern0pt}zd{\isadigit{0}}}\ \isavar{{\isasymphi}}{\isacharsemicolon}{\kern0pt}\ \isaconst{wfcW}\ \isafree{W}\ \isavar{{\isasymDelta}}{\isacharsemicolon}{\kern0pt}\ \isavar{{\isasymDelta}}\ {\isasymturnstile}\ \isafree{sS}\ {\isacharparenleft}{\kern0pt}\isavar{{\isasymsigma}}\ \isavar{k}{\isacharparenright}{\kern0pt}{\isacharsemicolon}{\kern0pt}\ \isavar{{\isasymDelta}}\ {\isasymturnstile}\ \isaconst{gml{\isacharunderscore}{\kern0pt}uTr}\ {\isacharparenleft}{\kern0pt}\isavar{{\isasymsigma}}\ \isavar{k}{\isacharparenright}{\kern0pt}{\isacharsemicolon}{\kern0pt}\ {\isasymAnd}\isabound{i}{\isachardot}{\kern0pt}\ \isaconst{free}\ \isabound{i}\ \isavar{{\isasymphi}}\ {\isasymLongrightarrow}\ \isavar{{\isasymDelta}}\ {\isasymturnstile}\ \isafree{sMem}\ {\isacharparenleft}{\kern0pt}\isavar{{\isasymsigma}}\ \isabound{i}{\isacharparenright}{\kern0pt}\ {\isacharparenleft}{\kern0pt}\isavar{{\isasymsigma}}\ \isavar{k}{\isacharparenright}{\kern0pt}{\isasymrbrakk}\ {\isasymLongrightarrow}\ \isaconst{gtg{\isacharunderscore}{\kern0pt}abs{\isadigit{4}}}\ \isavar{{\isasymDelta}}\ \isavar{{\isasymsigma}}\ {\isacharparenleft}{\kern0pt}\isaconst{gz{\isacharunderscore}{\kern0pt}tr}\ \isavar{{\isasymphi}}{\isacharparenright}{\kern0pt}\ {\isacharparenleft}{\kern0pt}\isaconst{gz{\isacharunderscore}{\kern0pt}tr}\ {\isacharparenleft}{\kern0pt}\isaconst{gtg{\isacharunderscore}{\kern0pt}rz}\ \isavar{k}\ \isavar{{\isasymphi}}{\isacharparenright}{\kern0pt}{\isacharparenright}{\kern0pt}}%
}%
\SNIP{Hybrids-Paper-Statements:thm:gtg-rel-rep-0}{%
\isakeywordONE{thm}\isamarkupfalse%
\ gtg{\isacharunderscore}{\kern0pt}rel{\isacharunderscore}{\kern0pt}rep%
\isanewline%
}%
\SNIP{Hybrids-Paper-Statements:thm:gtg-rel-rep-1}{%
\isa{{\isasymlbrakk}\isaconst{zf{\isacharunderscore}{\kern0pt}syntax{\isachardot}{\kern0pt}zz{\isacharunderscore}{\kern0pt}zwf}\ {\isasymlbrace}\isaconst{roNot}{\isasymrbrace}\ {\isasymlbrace}\isaconst{roOr}{\isasymrbrace}\ {\isasymlbrace}\isaconst{roEq}{\isasymrbrace}\ {\isadigit{1}}{\isadigit{0}}\ {\isadigit{1}}{\isadigit{1}}\ \isavar{{\isasymphi}}{\isacharsemicolon}{\kern0pt}\ \isaconst{wfcW}\ \isafree{W}\ \isavar{{\isasymDelta}}{\isacharsemicolon}{\kern0pt}\ {\isasymAnd}\isabound{i}{\isachardot}{\kern0pt}\ \isavar{{\isasymDelta}}\ {\isasymturnstile}\ \isafree{sS}\ {\isacharparenleft}{\kern0pt}\isavar{{\isasymsigma}}\ \isabound{i}{\isacharparenright}{\kern0pt}{\isacharsemicolon}{\kern0pt}\ \isavar{{\isasymsigma}}\ \isavar{K}\ {\isacharequal}{\kern0pt}\ \isavar{U}{\isacharsemicolon}{\kern0pt}\ \isavar{{\isasymDelta}}\ {\isasymturnstile}\ \isaconst{gml{\isacharunderscore}{\kern0pt}Univ{\isadigit{0}}}\ \isavar{U}{\isasymrbrakk}\ {\isasymLongrightarrow}\ \isavar{{\isasymDelta}}\ {\isasymturnstile}\ \isaconst{gtg{\isacharunderscore}{\kern0pt}R}\ \isavar{K}\ \isavar{{\isasymsigma}}\ {\isacharparenleft}{\kern0pt}\isaconst{zf{\isacharunderscore}{\kern0pt}syntax{\isachardot}{\kern0pt}zf{\isacharunderscore}{\kern0pt}rep}\ {\isasymlbrace}\isaconst{roNot}{\isasymrbrace}\ {\isasymlbrace}\isaconst{roOr}{\isasymrbrace}\ {\isasymlbrace}\isaconst{roEq}{\isasymrbrace}\ {\isadigit{1}}{\isadigit{0}}\ {\isadigit{1}}{\isadigit{1}}\ \isavar{{\isasymphi}}{\isacharparenright}{\kern0pt}}%
}%
\SNIP{Hybrids-Paper-Statements:thm:gtg-Univ0-down-0}{%
\isakeywordONE{thm}\isamarkupfalse%
\ gtg{\isacharunderscore}{\kern0pt}Univ{\isadigit{0}}{\isacharunderscore}{\kern0pt}down%
\isanewline%
}%
\SNIP{Hybrids-Paper-Statements:thm:gtg-Univ0-down-1}{%
\isa{{\isasymlbrakk}\isaconst{wfcW}\ \isafree{W}\ \isavar{{\isasymDelta}}{\isacharsemicolon}{\kern0pt}\ \isavar{{\isasymDelta}}\ {\isasymturnstile}\ \isafree{sS}\ \isavar{U}{\isacharsemicolon}{\kern0pt}\ \isavar{{\isasymDelta}}\ {\isasymturnstile}\ \isaconst{gml{\isacharunderscore}{\kern0pt}Univ{\isadigit{0}}}\ \isavar{U}{\isacharsemicolon}{\kern0pt}\ \isavar{{\isasymDelta}}\ {\isasymturnstile}\ \isafree{sS}\ \isavar{u}{\isacharsemicolon}{\kern0pt}\ \isavar{{\isasymDelta}}\ {\isasymturnstile}\ \isafree{sMem}\ \isavar{u}\ \isavar{U}{\isacharsemicolon}{\kern0pt}\ \isavar{{\isasymDelta}}\ {\isasymturnstile}\ \isaconst{gml{\isacharunderscore}{\kern0pt}Univ{\isadigit{0}}}\ \isavar{u}{\isasymrbrakk}\ {\isasymLongrightarrow}\ \isavar{{\isasymDelta}}\ {\isasymturnstile}\ \isaconst{gzms}\ {\isacharbrackleft}{\kern0pt}\isavar{u}{\isacharcomma}{\kern0pt}\ \isavar{U}{\isacharbrackright}{\kern0pt}\ {\isasymdownharpoonleft}\ \isaconst{gz{\isacharunderscore}{\kern0pt}tr}\ {\isacharparenleft}{\kern0pt}\isaconst{gtg{\isacharunderscore}{\kern0pt}rz}\ {\isadigit{1}}\ \isaconst{gtg{\isacharunderscore}{\kern0pt}cUniv{\isadigit{0}}}{\isacharparenright}{\kern0pt}}%
}%
\SNIP{Hybrids-Paper-Statements:thm:gtg-T-rel-gen-0}{%
\isakeywordONE{thm}\isamarkupfalse%
\ gtg{\isacharunderscore}{\kern0pt}T{\isacharunderscore}{\kern0pt}rel{\isacharunderscore}{\kern0pt}gen%
\isanewline%
}%
\SNIP{Hybrids-Paper-Statements:thm:gtg-T-rel-gen-1}{%
\isa{{\isasymlbrakk}\isaconst{wfcW}\ \isafree{W}\ \isavar{{\isasymGamma}}{\isacharsemicolon}{\kern0pt}\ \isavar{{\isasymGamma}}\ {\isasymturnstile}\ \isaconst{gtg{\isacharunderscore}{\kern0pt}T}\ {\isacharparenleft}{\kern0pt}\isaconst{Suc}\ \isavar{k}{\isacharparenright}{\kern0pt}{\isacharsemicolon}{\kern0pt}\ {\isasymAnd}\isabound{{\isasymDelta}}\ \isabound{V}{\isachardot}{\kern0pt}\ {\isasymlbrakk}\isaconst{wfcW}\ \isafree{W}\ \isabound{{\isasymDelta}}{\isacharsemicolon}{\kern0pt}\ \isabound{{\isasymDelta}}\ {\isasymturnstile}\ \isafree{sS}\ \isabound{V}{\isacharsemicolon}{\kern0pt}\ \isabound{{\isasymDelta}}\ {\isasymturnstile}\ \isaconst{gml{\isacharunderscore}{\kern0pt}Univ{\isadigit{0}}}\ \isabound{V}{\isasymrbrakk}\ {\isasymLongrightarrow}\ \isabound{{\isasymDelta}}\ {\isasymturnstile}\ \isaconst{gzms}\ {\isacharbrackleft}{\kern0pt}\isabound{V}{\isacharbrackright}{\kern0pt}\ {\isasymdownharpoonleft}\ \isaconst{gz{\isacharunderscore}{\kern0pt}tr}\ {\isacharparenleft}{\kern0pt}\isaconst{gtg{\isacharunderscore}{\kern0pt}rz}\ {\isadigit{0}}\ \isavar{ax}{\isacharparenright}{\kern0pt}{\isasymrbrakk}\ {\isasymLongrightarrow}\ \isavar{{\isasymGamma}}\ {\isasymturnstile}\ \isaconst{gz{\isacharunderscore}{\kern0pt}tr}\ {\isacharparenleft}{\kern0pt}\isaconst{gtg{\isacharunderscore}{\kern0pt}cRM}\ \isavar{k}\ \isavar{ax}{\isacharparenright}{\kern0pt}}%
}%
\SNIP{Hybrids-Paper-Statements:context:gml-nat-0}{%
\isakeywordONE{context}\isamarkupfalse%
\ gml{\isacharunderscore}{\kern0pt}nat%
}%
\SNIP{Hybrids-Paper-Statements:thm:gpg-inf-ne0-neq-0}{%
\isakeywordONE{thm}\isamarkupfalse%
\ gpg{\isacharunderscore}{\kern0pt}inf{\isacharunderscore}{\kern0pt}ne{\isadigit{0}}{\isacharunderscore}{\kern0pt}neq%
\isanewline%
}%
\SNIP{Hybrids-Paper-Statements:thm:gpg-inf-ne0-neq-1}{%
\isa{\isaconst{wfcW}\ \isafree{W}\ \isavar{{\isasymDelta}}\ {\isasymLongrightarrow}\ \isavar{{\isasymDelta}}\ {\isasymturnstile}\ \isafree{sEq}\ {\isacharparenleft}{\kern0pt}\isafree{sSep}\ \isaconst{gml{\isacharunderscore}{\kern0pt}N}\ {\isacharparenleft}{\kern0pt}\isactrlbold {\isasymlambda}{\isacharparenleft}{\kern0pt}\isactrlbold {\isasymnot}\isafree{sEq}\ \isactrlbold v\isactrlsub {\isadigit{0}}\ \isafree{sEmp}{\isacharparenright}{\kern0pt}{\isacharparenright}{\kern0pt}{\isacharparenright}{\kern0pt}\ \isaconst{gml{\isacharunderscore}{\kern0pt}N}\ \isactrlbold B\isasep\isanewline%
}%
\SNIP{Hybrids-Paper-Statements:thm:gpg-inf-ne0-neq-2}{%
\isaconst{wfcW}\ \isafree{W}\ \isavar{{\isasymDelta}}\ {\isasymLongrightarrow}\ \isavar{{\isasymDelta}}\ {\isasymturnstile}\ \isactrlbold {\isasymnot}\isafree{sEq}\ {\isacharparenleft}{\kern0pt}\isafree{sSep}\ \isaconst{gml{\isacharunderscore}{\kern0pt}N}\ {\isacharparenleft}{\kern0pt}\isactrlbold {\isasymlambda}{\isacharparenleft}{\kern0pt}\isactrlbold {\isasymnot}\isafree{sEq}\ \isactrlbold v\isactrlsub {\isadigit{0}}\ \isafree{sEmp}{\isacharparenright}{\kern0pt}{\isacharparenright}{\kern0pt}{\isacharparenright}{\kern0pt}\ \isaconst{gml{\isacharunderscore}{\kern0pt}N}}%
}%
\SNIP{Hybrids-Paper-Statements:thm:gpg-inf-refl-eq-0}{%
\isakeywordONE{thm}\isamarkupfalse%
\ gpg{\isacharunderscore}{\kern0pt}inf{\isacharunderscore}{\kern0pt}refl{\isacharunderscore}{\kern0pt}eq%
\isanewline%
}%
\SNIP{Hybrids-Paper-Statements:thm:gpg-inf-refl-eq-1}{%
\isa{\isaconst{wfcW}\ \isafree{W}\ \isavar{{\isasymDelta}}\ {\isasymLongrightarrow}\ \isavar{{\isasymDelta}}\ {\isasymturnstile}\ \isafree{sEq}\ {\isacharparenleft}{\kern0pt}\isafree{sSep}\ \isaconst{gml{\isacharunderscore}{\kern0pt}N}\ {\isacharparenleft}{\kern0pt}\isactrlbold {\isasymlambda}\isafree{sEq}\ \isactrlbold v\isactrlsub {\isadigit{0}}\ \isactrlbold v\isactrlsub {\isadigit{0}}{\isacharparenright}{\kern0pt}{\isacharparenright}{\kern0pt}\ \isaconst{gml{\isacharunderscore}{\kern0pt}N}\ \isactrlbold B\isasep\isanewline%
}%
\SNIP{Hybrids-Paper-Statements:thm:gpg-inf-refl-eq-2}{%
\isaconst{wfcW}\ \isafree{W}\ \isavar{{\isasymDelta}}\ {\isasymLongrightarrow}\ \isavar{{\isasymDelta}}\ {\isasymturnstile}\ \isafree{sEq}\ {\isacharparenleft}{\kern0pt}\isafree{sSep}\ \isaconst{gml{\isacharunderscore}{\kern0pt}N}\ {\isacharparenleft}{\kern0pt}\isactrlbold {\isasymlambda}\isafree{sEq}\ \isactrlbold v\isactrlsub {\isadigit{0}}\ \isactrlbold v\isactrlsub {\isadigit{0}}{\isacharparenright}{\kern0pt}{\isacharparenright}{\kern0pt}\ \isaconst{gml{\isacharunderscore}{\kern0pt}N}}%
}%
\SNIP{Hybrids-Paper-Statements:setup:9f5a9d14a3be3178-0-0}{%
hps{\isacharunderscore}{\kern0pt}prefer\ {\isacharbrackleft}{\kern0pt}{\isachardoublequote}{\kern0pt}grk{\isacharunderscore}{\kern0pt}ex{\isacharunderscore}{\kern0pt}A{\isadigit{0}}{\isachardoublequote}{\kern0pt}{\isacharcomma}{\kern0pt}\ {\isachardoublequote}{\kern0pt}grk{\isacharunderscore}{\kern0pt}ex{\isacharunderscore}{\kern0pt}id{\isachardoublequote}{\kern0pt}{\isacharcomma}{\kern0pt}\ {\isachardoublequote}{\kern0pt}gpg{\isacharunderscore}{\kern0pt}ctl{\isacharunderscore}{\kern0pt}PiNN{\isachardoublequote}{\kern0pt}{\isacharbrackright}{\kern0pt}%
}%
\SNIP{Hybrids-Paper-Statements:setup:9f5a9d14a3be3178-0}{%
\isakeywordONE{setup}\isamarkupfalse%
\ {\Cartouche{Hybrids-Paper-Statements:setup:9f5a9d14a3be3178}{0}{0}}%
\endisatagML
{\isafoldML}%
\isadelimML
\endisadelimML
\isadelimdocument
\endisadelimdocument
\isatagdocument%
}%
\SNIP{Hybrids-Paper-Statements:thm:sri-tab-def-0}{%
\isakeywordONE{thm}\isamarkupfalse%
\ sri{\isacharunderscore}{\kern0pt}tab{\isacharunderscore}{\kern0pt}def%
\isanewline%
}%
\SNIP{Hybrids-Paper-Statements:thm:sri-tab-def-1}{%
\isa{\isaconst{sri{\isacharunderscore}{\kern0pt}tab}\ \isavar{slt}\ \isavar{sR}\ \isavar{E}\ \isavar{ar}\ \isavar{lv}\ \isavar{ante}\ {\isasymequiv}\ \isaconst{sri{\isacharunderscore}{\kern0pt}ord}\ \isavar{sR}\ {\isasymand}\ \isaconst{sri{\isacharunderscore}{\kern0pt}tab{\isacharunderscore}{\kern0pt}axioms}\ \isavar{slt}\ \isavar{sR}\ \isavar{E}\ \isavar{ar}\ \isavar{lv}\ \isavar{ante}}%
}%
\SNIP{Hybrids-Paper-Statements:thm:sri-sound-axioms-def-0}{%
\isakeywordONE{thm}\isamarkupfalse%
\ sri{\isacharunderscore}{\kern0pt}sound{\isacharunderscore}{\kern0pt}axioms{\isacharunderscore}{\kern0pt}def%
\isanewline%
}%
\SNIP{Hybrids-Paper-Statements:thm:sri-sound-axioms-def-1}{%
\isa{\isaconst{sri{\isacharunderscore}{\kern0pt}sound{\isacharunderscore}{\kern0pt}axioms}\ \isavar{slt}\ \isavar{E}\ \isavar{ar}\ \isavar{lv}\ \isavar{ante}\ \isavar{X}\ {\isasymequiv}\ {\isasymforall}\isabound{P}\ \isabound{H}\ \isabound{c}{\isachardot}{\kern0pt}\ \isavar{X}\ \isabound{P}\ \isabound{H}\ \isabound{c}\ {\isasymlongrightarrow}\ \isaconst{prf{\isacharunderscore}{\kern0pt}derives{\isachardot}{\kern0pt}valid}\ {\isacharparenleft}{\kern0pt}\isaconst{sri{\isacharunderscore}{\kern0pt}host{\isachardot}{\kern0pt}sri{\isacharunderscore}{\kern0pt}derives}\ \isavar{E}\ \isavar{ar}\ \isavar{ante}\ \isavar{X}\ {\isacharparenleft}{\kern0pt}{\isasymlambda}{\isacharunderscore}{\kern0pt}\ {\isacharunderscore}{\kern0pt}{\isachardot}{\kern0pt}\ {\isacharbrackleft}{\kern0pt}{\isacharbrackright}{\kern0pt}{\isacharparenright}{\kern0pt}{\isacharparenright}{\kern0pt}\ \isabound{P}\ {\isasymlongrightarrow}\ {\isacharparenleft}{\kern0pt}{\isasymforall}\isabound{H{\isacharprime}{\kern0pt}}\ \isabound{c{\isacharprime}{\kern0pt}}{\isachardot}{\kern0pt}\ \isabound{P}\ {\isasymC}{\isasymlbrakk}\isabound{H{\isacharprime}{\kern0pt}}\ {\isasymturnstile}\ \isabound{c{\isacharprime}{\kern0pt}}{\isasymrbrakk}\ {\isasymlongrightarrow}\ \isaconst{wfcW}\ {\isacharparenleft}{\kern0pt}\isaconst{rga{\isachardot}{\kern0pt}wftx}\ \isavar{E}{\isacharparenright}{\kern0pt}\ \isabound{H{\isacharprime}{\kern0pt}}\ {\isasymlongrightarrow}\ \isaconst{sri{\isacharunderscore}{\kern0pt}host{\isachardot}{\kern0pt}sri{\isacharunderscore}{\kern0pt}owsjt}\ \isavar{slt}\ \isavar{E}\ \isavar{ar}\ \isavar{lv}\ \isavar{ante}\ \isavar{X}\ {\isacharparenleft}{\kern0pt}{\isasymlambda}{\isacharunderscore}{\kern0pt}\ {\isacharunderscore}{\kern0pt}{\isachardot}{\kern0pt}\ {\isacharbrackleft}{\kern0pt}{\isacharbrackright}{\kern0pt}{\isacharparenright}{\kern0pt}\ \isabound{H{\isacharprime}{\kern0pt}}\ \isabound{c{\isacharprime}{\kern0pt}}{\isacharparenright}{\kern0pt}\ {\isasymlongrightarrow}\ \isaconst{wfcW}\ {\isacharparenleft}{\kern0pt}\isaconst{rga{\isachardot}{\kern0pt}wftx}\ \isavar{E}{\isacharparenright}{\kern0pt}\ \isabound{H}\ {\isasymlongrightarrow}\ \isaconst{sri{\isacharunderscore}{\kern0pt}host{\isachardot}{\kern0pt}sri{\isacharunderscore}{\kern0pt}owsjt}\ \isavar{slt}\ \isavar{E}\ \isavar{ar}\ \isavar{lv}\ \isavar{ante}\ \isavar{X}\ {\isacharparenleft}{\kern0pt}{\isasymlambda}{\isacharunderscore}{\kern0pt}\ {\isacharunderscore}{\kern0pt}{\isachardot}{\kern0pt}\ {\isacharbrackleft}{\kern0pt}{\isacharbrackright}{\kern0pt}{\isacharparenright}{\kern0pt}\ \isabound{H}\ \isabound{c}}%
}%
\SNIP{Hybrids-Paper-Statements:thm:grk-imp-def-0}{%
\isakeywordONE{thm}\isamarkupfalse%
\ grk{\isacharunderscore}{\kern0pt}imp{\isacharunderscore}{\kern0pt}def%
\isanewline%
}%
\SNIP{Hybrids-Paper-Statements:thm:grk-imp-def-1}{%
\isa{\isaconst{grk{\isacharunderscore}{\kern0pt}imp}\ \isavar{D}\ \isavar{x}\ \isavar{x{\isacharprime}{\kern0pt}}\ \isavar{w}\ \isavar{es}\ \isavar{b}\ {\isasymequiv}\ \isaconst{rga{\isachardot}{\kern0pt}app{\isacharunderscore}{\kern0pt}spine}\ {\isacharparenleft}{\kern0pt}\isaconst{trmOpr}\ {\isacharparenleft}{\kern0pt}\isaconst{grk{\isacharunderscore}{\kern0pt}enc}\ {\isacharparenleft}{\kern0pt}\isavar{D}{\isacharcomma}{\kern0pt}\ \isaconst{length}\ \isavar{es}{\isacharparenright}{\kern0pt}{\isacharparenright}{\kern0pt}\ {\isadigit{0}}\ {\isacharbrackleft}{\kern0pt}{\isacharbrackright}{\kern0pt}{\isacharparenright}{\kern0pt}\ {\isacharparenleft}{\kern0pt}\isavar{x}\ {\isacharhash}{\kern0pt}\ \isavar{x{\isacharprime}{\kern0pt}}\ {\isacharhash}{\kern0pt}\ \isavar{w}\ {\isacharhash}{\kern0pt}\ \isavar{es}\ {\isacharat}{\kern0pt}\ {\isacharbrackleft}{\kern0pt}\isavar{b}{\isacharbrackright}{\kern0pt}{\isacharparenright}{\kern0pt}}%
}%
\SNIP{Hybrids-Paper-Statements:thm:grk-E-def-0}{%
\isakeywordONE{thm}\isamarkupfalse%
\ grk{\isacharunderscore}{\kern0pt}E{\isacharunderscore}{\kern0pt}def%
\isanewline%
}%
\SNIP{Hybrids-Paper-Statements:thm:grk-E-def-1}{%
\isa{\isaconst{grk{\isacharunderscore}{\kern0pt}E}\ {\isasymequiv}\ \isaconst{range}\ \isaconst{grk{\isacharunderscore}{\kern0pt}enc}}%
}%
\SNIP{Hybrids-Paper-Statements:thm:grk-ar-def-0}{%
\isakeywordONE{thm}\isamarkupfalse%
\ grk{\isacharunderscore}{\kern0pt}ar{\isacharunderscore}{\kern0pt}def%
\isanewline%
}%
\SNIP{Hybrids-Paper-Statements:thm:grk-ar-def-1}{%
\isa{\isaconst{grk{\isacharunderscore}{\kern0pt}ar}\ \isavar{k}\ {\isasymequiv}\ case\ \isaconst{grk{\isacharunderscore}{\kern0pt}dec}\ \isavar{k}\ of\ \isaconst{None}\ {\isasymRightarrow}\ {\isadigit{0}}\ {\isacharbar}{\kern0pt}\ \isaconst{Some}\ {\isacharparenleft}{\kern0pt}\isabound{D}{\isacharcomma}{\kern0pt}\ \isabound{n}{\isacharparenright}{\kern0pt}\ {\isasymRightarrow}\ {\isadigit{3}}\ {\isacharplus}{\kern0pt}\ \isabound{n}}%
}%
\SNIP{Hybrids-Paper-Statements:thm:grk-lv-def-0}{%
\isakeywordONE{thm}\isamarkupfalse%
\ grk{\isacharunderscore}{\kern0pt}lv{\isacharunderscore}{\kern0pt}def%
\isanewline%
}%
\SNIP{Hybrids-Paper-Statements:thm:grk-lv-def-1}{%
\isa{\isaconst{grk{\isacharunderscore}{\kern0pt}lv}\ \isavar{k}\ {\isasymequiv}\ case\ \isaconst{grk{\isacharunderscore}{\kern0pt}dec}\ \isavar{k}\ of\ \isaconst{None}\ {\isasymRightarrow}\ {\isadigit{0}}\ {\isacharbar}{\kern0pt}\ \isaconst{Some}\ {\isacharparenleft}{\kern0pt}\isabound{D}{\isacharcomma}{\kern0pt}\ \isabound{n}{\isacharparenright}{\kern0pt}\ {\isasymRightarrow}\ \isaconst{rim{\isacharunderscore}{\kern0pt}tsz}\ \isabound{D}}%
}%
\SNIP{Hybrids-Paper-Statements:thm:grk-ante-def-0}{%
\isakeywordONE{thm}\isamarkupfalse%
\ grk{\isacharunderscore}{\kern0pt}ante{\isacharunderscore}{\kern0pt}def%
\isanewline%
}%
\SNIP{Hybrids-Paper-Statements:thm:grk-ante-def-1}{%
\isa{\isaconst{grk{\isacharunderscore}{\kern0pt}ante}\ \isavar{k}\ \isavar{ts}\ {\isasymequiv}\ case\ \isaconst{grk{\isacharunderscore}{\kern0pt}dec}\ \isavar{k}\ of\ \isaconst{None}\ {\isasymRightarrow}\ \isactrlbold v\isactrlsub {\isadigit{0}}\ {\isacharbar}{\kern0pt}\ \isaconst{Some}\ {\isacharparenleft}{\kern0pt}\isabound{D}{\isacharcomma}{\kern0pt}\ \isabound{n}{\isacharparenright}{\kern0pt}\ {\isasymRightarrow}\ \isaconst{rga{\isachardot}{\kern0pt}rim{\isacharunderscore}{\kern0pt}hyp}\ \isaconst{grk{\isacharunderscore}{\kern0pt}imp}\ \isabound{D}\ \isaconst{gmsV}\ {\isacharparenleft}{\kern0pt}\isaconst{drop}\ {\isadigit{3}}\ \isavar{ts}{\isacharparenright}{\kern0pt}\ {\isacharparenleft}{\kern0pt}\isavar{ts}\ {\isacharbang}{\kern0pt}\ {\isadigit{0}}{\isacharparenright}{\kern0pt}\ {\isacharparenleft}{\kern0pt}\isavar{ts}\ {\isacharbang}{\kern0pt}\ {\isadigit{1}}{\isacharparenright}{\kern0pt}\ {\isacharparenleft}{\kern0pt}\isavar{ts}\ {\isacharbang}{\kern0pt}\ {\isadigit{2}}{\isacharparenright}{\kern0pt}}%
}%
\SNIP{Hybrids-Paper-Statements:thm:rim-host-axioms-def-0}{%
\isakeywordONE{thm}\isamarkupfalse%
\ rim{\isacharunderscore}{\kern0pt}host{\isacharunderscore}{\kern0pt}axioms{\isacharunderscore}{\kern0pt}def%
\isanewline%
}%
\SNIP{Hybrids-Paper-Statements:thm:rim-host-axioms-def-1}{%
\isa{\isaconst{rim{\isacharunderscore}{\kern0pt}host{\isacharunderscore}{\kern0pt}axioms}\ \isavar{W}\ \isavar{ent}\ \isavar{adm}\ \isavar{imp}\ {\isasymequiv}\ {\isacharparenleft}{\kern0pt}{\isacharparenleft}{\kern0pt}{\isasymforall}\isabound{{\isasymsigma}}\ \isabound{X}{\isachardot}{\kern0pt}\ \isavar{adm}\ {\isacharparenleft}{\kern0pt}\isaconst{gms{\isacharunderscore}{\kern0pt}subT}\ \isabound{{\isasymsigma}}\ \isabound{X}{\isacharparenright}{\kern0pt}\ {\isacharequal}{\kern0pt}\ \isavar{adm}\ \isabound{X}{\isacharparenright}{\kern0pt}\ {\isasymand}\ \isaconst{rga{\isachardot}{\kern0pt}rim{\isacharunderscore}{\kern0pt}impS}\ \isavar{imp}{\isacharparenright}{\kern0pt}\ {\isasymand}\ {\isacharparenleft}{\kern0pt}{\isasymforall}\isabound{x}\ \isabound{x{\isacharprime}{\kern0pt}}\ \isabound{w}\ \isabound{es}\ \isabound{b}\ \isabound{D}{\isachardot}{\kern0pt}\ \isavar{W}\ \isabound{x}\ {\isasymlongrightarrow}\ \isavar{W}\ \isabound{x{\isacharprime}{\kern0pt}}\ {\isasymlongrightarrow}\ \isavar{W}\ \isabound{w}\ {\isasymlongrightarrow}\ {\isacharparenleft}{\kern0pt}{\isasymforall}\isabound{e}{\isasymin}\isaconst{set}\ \isabound{es}{\isachardot}{\kern0pt}\ \isavar{W}\ \isabound{e}{\isacharparenright}{\kern0pt}\ {\isasymlongrightarrow}\ \isavar{W}\ \isabound{b}\ {\isasymlongrightarrow}\ \isavar{W}\ {\isacharparenleft}{\kern0pt}\isavar{imp}\ \isabound{D}\ \isabound{x}\ \isabound{x{\isacharprime}{\kern0pt}}\ \isabound{w}\ \isabound{es}\ \isabound{b}{\isacharparenright}{\kern0pt}{\isacharparenright}{\kern0pt}\ {\isasymand}\ {\isacharparenleft}{\kern0pt}{\isasymforall}\isabound{D}\ \isabound{{\isasymGamma}}\ \isabound{x}\ \isabound{x{\isacharprime}{\kern0pt}}\ \isabound{w}\ \isabound{es}\ \isabound{b}{\isachardot}{\kern0pt}\ \isavar{adm}\ \isabound{D}\ {\isasymlongrightarrow}\ \isavar{ent}\ \isabound{{\isasymGamma}}\ {\isacharparenleft}{\kern0pt}\isaconst{rga{\isachardot}{\kern0pt}trmNat}\ \isabound{x}{\isacharparenright}{\kern0pt}\ {\isasymlongrightarrow}\ \isavar{ent}\ \isabound{{\isasymGamma}}\ {\isacharparenleft}{\kern0pt}\isaconst{rga{\isachardot}{\kern0pt}trmNat}\ \isabound{x{\isacharprime}{\kern0pt}}{\isacharparenright}{\kern0pt}\ {\isasymlongrightarrow}\ \isavar{ent}\ \isabound{{\isasymGamma}}\ {\isacharparenleft}{\kern0pt}\isaconst{rga{\isachardot}{\kern0pt}trmNat}\ \isabound{w}{\isacharparenright}{\kern0pt}\ {\isasymlongrightarrow}\ {\isacharparenleft}{\kern0pt}{\isasymforall}\isabound{e}{\isasymin}\isaconst{set}\ \isabound{es}{\isachardot}{\kern0pt}\ \isavar{ent}\ \isabound{{\isasymGamma}}\ {\isacharparenleft}{\kern0pt}\isaconst{rga{\isachardot}{\kern0pt}trmNat}\ \isabound{e}{\isacharparenright}{\kern0pt}{\isacharparenright}{\kern0pt}\ {\isasymlongrightarrow}\ \isavar{ent}\ {\isacharparenleft}{\kern0pt}\isaconst{rga{\isachardot}{\kern0pt}rim{\isacharunderscore}{\kern0pt}hyp}\ \isavar{imp}\ \isabound{D}\ \isaconst{gmsV}\ \isabound{es}\ \isabound{x}\ \isabound{x{\isacharprime}{\kern0pt}}\ \isabound{w}\ {\isasymtriangleright}\ \isabound{{\isasymGamma}}{\isacharparenright}{\kern0pt}\ \isabound{b}\ {\isasymlongrightarrow}\ \isavar{ent}\ \isabound{{\isasymGamma}}\ {\isacharparenleft}{\kern0pt}\isavar{imp}\ \isabound{D}\ \isabound{x}\ \isabound{x{\isacharprime}{\kern0pt}}\ \isabound{w}\ \isabound{es}\ \isabound{b}{\isacharparenright}{\kern0pt}{\isacharparenright}{\kern0pt}\ {\isasymand}\ {\isacharparenleft}{\kern0pt}{\isasymforall}\isabound{{\isasymGamma}}\ \isabound{D}\ \isabound{x}\ \isabound{x{\isacharprime}{\kern0pt}}\ \isabound{w}\ \isabound{es}\ \isabound{b}{\isachardot}{\kern0pt}\ \isavar{ent}\ \isabound{{\isasymGamma}}\ {\isacharparenleft}{\kern0pt}\isavar{imp}\ \isabound{D}\ \isabound{x}\ \isabound{x{\isacharprime}{\kern0pt}}\ \isabound{w}\ \isabound{es}\ \isabound{b}{\isacharparenright}{\kern0pt}\ {\isasymlongrightarrow}\ \isavar{ent}\ \isabound{{\isasymGamma}}\ {\isacharparenleft}{\kern0pt}\isaconst{rga{\isachardot}{\kern0pt}rim{\isacharunderscore}{\kern0pt}hyp}\ \isavar{imp}\ \isabound{D}\ \isaconst{gmsV}\ \isabound{es}\ \isabound{x}\ \isabound{x{\isacharprime}{\kern0pt}}\ \isabound{w}{\isacharparenright}{\kern0pt}\ {\isasymlongrightarrow}\ \isavar{W}\ \isabound{b}\ {\isasymlongrightarrow}\ \isavar{ent}\ \isabound{{\isasymGamma}}\ \isabound{b}{\isacharparenright}{\kern0pt}}%
}%
\SNIP{Hybrids-Paper-Statements:thm:rim-host-top-axioms-def-0}{%
\isakeywordONE{thm}\isamarkupfalse%
\ rim{\isacharunderscore}{\kern0pt}host{\isacharunderscore}{\kern0pt}top{\isacharunderscore}{\kern0pt}axioms{\isacharunderscore}{\kern0pt}def%
\isanewline%
}%
\SNIP{Hybrids-Paper-Statements:thm:rim-host-top-axioms-def-1}{%
\isa{\isaconst{rim{\isacharunderscore}{\kern0pt}host{\isacharunderscore}{\kern0pt}top{\isacharunderscore}{\kern0pt}axioms}\ \isavar{W}\ \isavar{ent}\ \isavar{imp}\ {\isasymequiv}\ {\isacharparenleft}{\kern0pt}\isaconst{rga{\isachardot}{\kern0pt}rim{\isacharunderscore}{\kern0pt}impS}\ \isavar{imp}\ {\isasymand}\ {\isacharparenleft}{\kern0pt}{\isasymforall}\isabound{x}\ \isabound{x{\isacharprime}{\kern0pt}}\ \isabound{w}\ \isabound{es}\ \isabound{b}\ \isabound{D}{\isachardot}{\kern0pt}\ \isavar{W}\ \isabound{x}\ {\isasymlongrightarrow}\ \isavar{W}\ \isabound{x{\isacharprime}{\kern0pt}}\ {\isasymlongrightarrow}\ \isavar{W}\ \isabound{w}\ {\isasymlongrightarrow}\ {\isacharparenleft}{\kern0pt}{\isasymforall}\isabound{e}{\isasymin}\isaconst{set}\ \isabound{es}{\isachardot}{\kern0pt}\ \isavar{W}\ \isabound{e}{\isacharparenright}{\kern0pt}\ {\isasymlongrightarrow}\ \isavar{W}\ \isabound{b}\ {\isasymlongrightarrow}\ \isavar{W}\ {\isacharparenleft}{\kern0pt}\isavar{imp}\ \isabound{D}\ \isabound{x}\ \isabound{x{\isacharprime}{\kern0pt}}\ \isabound{w}\ \isabound{es}\ \isabound{b}{\isacharparenright}{\kern0pt}{\isacharparenright}{\kern0pt}{\isacharparenright}{\kern0pt}\ {\isasymand}\ {\isacharparenleft}{\kern0pt}{\isasymforall}\isabound{{\isasymGamma}}\ \isabound{x}\ \isabound{x{\isacharprime}{\kern0pt}}\ \isabound{w}\ \isabound{es}\ \isabound{D}\ \isabound{b}{\isachardot}{\kern0pt}\ \isavar{ent}\ \isabound{{\isasymGamma}}\ {\isacharparenleft}{\kern0pt}\isaconst{rga{\isachardot}{\kern0pt}trmNat}\ \isabound{x}{\isacharparenright}{\kern0pt}\ {\isasymlongrightarrow}\ \isavar{ent}\ \isabound{{\isasymGamma}}\ {\isacharparenleft}{\kern0pt}\isaconst{rga{\isachardot}{\kern0pt}trmNat}\ \isabound{x{\isacharprime}{\kern0pt}}{\isacharparenright}{\kern0pt}\ {\isasymlongrightarrow}\ \isavar{ent}\ \isabound{{\isasymGamma}}\ {\isacharparenleft}{\kern0pt}\isaconst{rga{\isachardot}{\kern0pt}trmNat}\ \isabound{w}{\isacharparenright}{\kern0pt}\ {\isasymlongrightarrow}\ {\isacharparenleft}{\kern0pt}{\isasymforall}\isabound{e}{\isasymin}\isaconst{set}\ \isabound{es}{\isachardot}{\kern0pt}\ \isavar{ent}\ \isabound{{\isasymGamma}}\ {\isacharparenleft}{\kern0pt}\isaconst{rga{\isachardot}{\kern0pt}trmNat}\ \isabound{e}{\isacharparenright}{\kern0pt}{\isacharparenright}{\kern0pt}\ {\isasymlongrightarrow}\ \isavar{ent}\ {\isacharparenleft}{\kern0pt}\isaconst{rga{\isachardot}{\kern0pt}rim{\isacharunderscore}{\kern0pt}hyp}\ \isavar{imp}\ \isabound{D}\ \isaconst{gmsV}\ \isabound{es}\ \isabound{x}\ \isabound{x{\isacharprime}{\kern0pt}}\ \isabound{w}\ {\isasymtriangleright}\ \isabound{{\isasymGamma}}{\isacharparenright}{\kern0pt}\ \isabound{b}\ {\isasymlongrightarrow}\ \isavar{ent}\ \isabound{{\isasymGamma}}\ {\isacharparenleft}{\kern0pt}\isavar{imp}\ \isabound{D}\ \isabound{x}\ \isabound{x{\isacharprime}{\kern0pt}}\ \isabound{w}\ \isabound{es}\ \isabound{b}{\isacharparenright}{\kern0pt}{\isacharparenright}{\kern0pt}\ {\isasymand}\ {\isacharparenleft}{\kern0pt}{\isasymforall}\isabound{{\isasymGamma}}\ \isabound{D}\ \isabound{x}\ \isabound{x{\isacharprime}{\kern0pt}}\ \isabound{w}\ \isabound{es}\ \isabound{b}{\isachardot}{\kern0pt}\ \isavar{ent}\ \isabound{{\isasymGamma}}\ {\isacharparenleft}{\kern0pt}\isavar{imp}\ \isabound{D}\ \isabound{x}\ \isabound{x{\isacharprime}{\kern0pt}}\ \isabound{w}\ \isabound{es}\ \isabound{b}{\isacharparenright}{\kern0pt}\ {\isasymlongrightarrow}\ \isavar{ent}\ \isabound{{\isasymGamma}}\ {\isacharparenleft}{\kern0pt}\isaconst{rga{\isachardot}{\kern0pt}rim{\isacharunderscore}{\kern0pt}hyp}\ \isavar{imp}\ \isabound{D}\ \isaconst{gmsV}\ \isabound{es}\ \isabound{x}\ \isabound{x{\isacharprime}{\kern0pt}}\ \isabound{w}{\isacharparenright}{\kern0pt}\ {\isasymlongrightarrow}\ \isavar{W}\ \isabound{b}\ {\isasymlongrightarrow}\ \isavar{ent}\ \isabound{{\isasymGamma}}\ \isabound{b}{\isacharparenright}{\kern0pt}}%
}%
\SNIP{Hybrids-Paper-Statements:thm:renp-def-0}{%
\isakeywordONE{thm}\isamarkupfalse%
\ renp{\isacharunderscore}{\kern0pt}def%
\isanewline%
}%
\SNIP{Hybrids-Paper-Statements:thm:renp-def-1}{%
\isa{\isaconst{renp}\ \isavar{p}\ {\isasymequiv}\ {\isasymexists}\isabound{sf}{\isachardot}{\kern0pt}\ \isaconst{renp{\isacharunderscore}{\kern0pt}drep}\ \isabound{sf}\ \isavar{p}}%
}%
\SNIP{Hybrids-Paper-Statements:thm:recs-def-0}{%
\isakeywordONE{thm}\isamarkupfalse%
\ recs{\isacharunderscore}{\kern0pt}def%
\isanewline%
}%
\SNIP{Hybrids-Paper-Statements:thm:recs-def-1}{%
\isa{\isaconst{recs}\ \isavar{S}\ {\isasymequiv}\ \isaconst{recp}\ {\isacharparenleft}{\kern0pt}{\isasymlambda}\isabound{x}{\isachardot}{\kern0pt}\ \isabound{x}\ {\isasymin}\ \isavar{S}{\isacharparenright}{\kern0pt}}%
}%
\SNIP{Hybrids-Paper-Statements:thm:diagK-def-0}{%
\isakeywordONE{thm}\isamarkupfalse%
\ diagK{\isacharunderscore}{\kern0pt}def%
\isanewline%
}%
\SNIP{Hybrids-Paper-Statements:thm:diagK-def-1}{%
\isa{\isaconst{diagK}\ {\isasymequiv}\ {\isacharbraceleft}{\kern0pt}\isabound{x}{\isachardot}{\kern0pt}\ \isaconst{sfdomp}\ \isaconst{sfApp}\ {\isasymlangle}\isabound{x}{\isacharcomma}{\kern0pt}\isabound{x}{\isasymrangle}{\isacharbraceright}{\kern0pt}}%
}%
\SNIP{Hybrids-Paper-Statements:thm:sri-tab-re-axioms-def-0}{%
\isakeywordONE{thm}\isamarkupfalse%
\ sri{\isacharunderscore}{\kern0pt}tab{\isacharunderscore}{\kern0pt}re{\isacharunderscore}{\kern0pt}axioms{\isacharunderscore}{\kern0pt}def%
\isanewline%
}%
\SNIP{Hybrids-Paper-Statements:thm:sri-tab-re-axioms-def-1}{%
\isa{\isaconst{sri{\isacharunderscore}{\kern0pt}tab{\isacharunderscore}{\kern0pt}re{\isacharunderscore}{\kern0pt}axioms}\ \isavar{E}\ \isavar{ar}\ \isavar{ante}\ \isavar{arC}\ \isavar{anteC}\ {\isasymequiv}\ {\isacharparenleft}{\kern0pt}\isaconst{n{\isadigit{2}}pr}\ {\isacharparenleft}{\kern0pt}{\isasymlambda}\isabound{x}\ \isabound{y}{\isachardot}{\kern0pt}\ {\isasymlbrace}\isabound{x}\ {\isasymin}\ \isavar{E}{\isasymrbrace}{\isacharparenright}{\kern0pt}\ {\isasymand}\ \isaconst{n{\isadigit{2}}pr}\ \isavar{arC}{\isacharparenright}{\kern0pt}\ {\isasymand}\ {\isacharparenleft}{\kern0pt}{\isasymforall}\isabound{k}\ \isabound{y}{\isachardot}{\kern0pt}\ \isabound{k}\ {\isasymin}\ \isavar{E}\ {\isasymlongrightarrow}\ \isavar{arC}\ \isabound{k}\ \isabound{y}\ {\isacharequal}{\kern0pt}\ \isavar{ar}\ \isabound{k}{\isacharparenright}{\kern0pt}\ {\isasymand}\ \isaconst{n{\isadigit{2}}pr}\ \isavar{anteC}\ {\isasymand}\ {\isacharparenleft}{\kern0pt}{\isasymforall}\isabound{k}\ \isabound{ts}{\isachardot}{\kern0pt}\ \isabound{k}\ {\isasymin}\ \isavar{E}\ {\isasymlongrightarrow}\ \isaconst{length}\ \isabound{ts}\ {\isacharequal}{\kern0pt}\ \isavar{ar}\ \isabound{k}\ {\isasymlongrightarrow}\ \isavar{anteC}\ \isabound{k}\ {\isasymlbrace}\isabound{ts}{\isasymrbrace}\ {\isacharequal}{\kern0pt}\ {\isasymlbrace}\isavar{ante}\ \isabound{k}\ \isabound{ts}{\isasymrbrace}{\isacharparenright}{\kern0pt}}%
}%
\SNIP{Hybrids-Paper-Statements:thm:rsxA-def-0}{%
\isakeywordONE{thm}\isamarkupfalse%
\ rsxA{\isacharunderscore}{\kern0pt}def%
\isanewline%
}%
\SNIP{Hybrids-Paper-Statements:thm:rsxA-def-1}{%
\isa{\isaconst{rsxA}\ {\isasymequiv}\ {\isacharbraceleft}{\kern0pt}\isabound{x}{\isachardot}{\kern0pt}\ {\isasymexists}\isabound{s}{\isachardot}{\kern0pt}\ \isaconst{sfApp}\ {\isasymlangle}\isabound{x}{\isacharcomma}{\kern0pt}\isabound{x}{\isasymrangle}\ \isabound{s}\ {\isacharequal}{\kern0pt}\ \isaconst{Suc}\ {\isadigit{0}}{\isacharbraceright}{\kern0pt}}%
}%
\SNIP{Hybrids-Paper-Statements:thm:rsxB-def-0}{%
\isakeywordONE{thm}\isamarkupfalse%
\ rsxB{\isacharunderscore}{\kern0pt}def%
\isanewline%
}%
\SNIP{Hybrids-Paper-Statements:thm:rsxB-def-1}{%
\isa{\isaconst{rsxB}\ {\isasymequiv}\ {\isacharbraceleft}{\kern0pt}\isabound{x}{\isachardot}{\kern0pt}\ {\isasymexists}\isabound{s}{\isachardot}{\kern0pt}\ \isaconst{sfApp}\ {\isasymlangle}\isabound{x}{\isacharcomma}{\kern0pt}\isabound{x}{\isasymrangle}\ \isabound{s}\ {\isacharequal}{\kern0pt}\ \isaconst{Suc}\ {\isacharparenleft}{\kern0pt}\isaconst{Suc}\ {\isadigit{0}}{\isacharparenright}{\kern0pt}{\isacharbraceright}{\kern0pt}}%
}%
\SNIP{Hybrids-Paper-Statements:thm:ros-insep-0}{%
\isakeywordONE{thm}\isamarkupfalse%
\ ros{\isacharunderscore}{\kern0pt}insep%
\isanewline%
}%
\SNIP{Hybrids-Paper-Statements:thm:ros-insep-1}{%
\isa{{\isasymlbrakk}\isaconst{recs}\ \isavar{C}{\isacharsemicolon}{\kern0pt}\ \isaconst{rsxA}\ {\isasymsubseteq}\ \isavar{C}{\isacharsemicolon}{\kern0pt}\ \isavar{C}\ {\isasyminter}\ \isaconst{rsxB}\ {\isacharequal}{\kern0pt}\ {\isacharbraceleft}{\kern0pt}{\isacharbraceright}{\kern0pt}{\isasymrbrakk}\ {\isasymLongrightarrow}\ \isaconst{False}}%
}%
\SNIP{Hybrids-Paper-Statements:thm:sri-tab-lv-def-0}{%
\isakeywordONE{thm}\isamarkupfalse%
\ sri{\isacharunderscore}{\kern0pt}tab{\isacharunderscore}{\kern0pt}lv{\isacharunderscore}{\kern0pt}def%
\isanewline%
}%
\SNIP{Hybrids-Paper-Statements:thm:sri-tab-lv-def-1}{%
\isa{\isaconst{sri{\isacharunderscore}{\kern0pt}tab{\isacharunderscore}{\kern0pt}lv}\ \isavar{slt}\ \isavar{sR}\ \isavar{E}\ \isavar{ar}\ \isavar{lv}\ \isavar{ante}\ {\isasymequiv}\ \isaconst{sri{\isacharunderscore}{\kern0pt}tab}\ \isavar{slt}\ \isavar{sR}\ \isavar{E}\ \isavar{ar}\ \isavar{lv}\ \isavar{ante}\ {\isasymand}\ \isaconst{sri{\isacharunderscore}{\kern0pt}tab{\isacharunderscore}{\kern0pt}lv{\isacharunderscore}{\kern0pt}axioms}\ \isavar{E}\ \isavar{ar}\ \isavar{lv}\ \isavar{ante}}%
}%
\SNIP{Hybrids-Paper-Statements:thm:sri-tab-lv-axioms-def-0}{%
\isakeywordONE{thm}\isamarkupfalse%
\ sri{\isacharunderscore}{\kern0pt}tab{\isacharunderscore}{\kern0pt}lv{\isacharunderscore}{\kern0pt}axioms{\isacharunderscore}{\kern0pt}def%
\isanewline%
}%
\SNIP{Hybrids-Paper-Statements:thm:sri-tab-lv-axioms-def-1}{%
\isa{\isaconst{sri{\isacharunderscore}{\kern0pt}tab{\isacharunderscore}{\kern0pt}lv{\isacharunderscore}{\kern0pt}axioms}\ \isavar{E}\ \isavar{ar}\ \isavar{lv}\ \isavar{ante}\ {\isasymequiv}\ {\isasymforall}\isabound{k}\ \isabound{ts}{\isachardot}{\kern0pt}\ \isabound{k}\ {\isasymin}\ \isavar{E}\ {\isasymlongrightarrow}\ \isaconst{length}\ \isabound{ts}\ {\isacharequal}{\kern0pt}\ \isavar{ar}\ \isabound{k}\ {\isasymlongrightarrow}\ {\isacharparenleft}{\kern0pt}{\isasymforall}\isabound{t}{\isasymin}\isaconst{set}\ \isabound{ts}{\isachardot}{\kern0pt}\ \isaconst{sri{\isacharunderscore}{\kern0pt}ok}\ \isavar{E}\ {\isacharparenleft}{\kern0pt}{\isasymlambda}\isabound{j}{\isachardot}{\kern0pt}\ \isavar{lv}\ \isabound{j}\ {\isacharless}{\kern0pt}\ \isavar{lv}\ \isabound{k}{\isacharparenright}{\kern0pt}\ \isabound{t}{\isacharparenright}{\kern0pt}\ {\isasymlongrightarrow}\ \isaconst{sri{\isacharunderscore}{\kern0pt}ok}\ \isavar{E}\ {\isacharparenleft}{\kern0pt}{\isasymlambda}\isabound{j}{\isachardot}{\kern0pt}\ \isavar{lv}\ \isabound{j}\ {\isacharless}{\kern0pt}\ \isavar{lv}\ \isabound{k}{\isacharparenright}{\kern0pt}\ {\isacharparenleft}{\kern0pt}\isavar{ante}\ \isabound{k}\ \isabound{ts}{\isacharparenright}{\kern0pt}}%
}%
\SNIP{Hybrids-Paper-Statements:thm:sri-ord-def-0}{%
\isakeywordONE{thm}\isamarkupfalse%
\ sri{\isacharunderscore}{\kern0pt}ord{\isacharunderscore}{\kern0pt}def%
\isanewline%
}%
\SNIP{Hybrids-Paper-Statements:thm:sri-ord-def-1}{%
\isa{\isaconst{sri{\isacharunderscore}{\kern0pt}ord}\ \isavar{sR}\ {\isasymequiv}\ {\isacharparenleft}{\kern0pt}{\isasymforall}\isabound{r}{\isachardot}{\kern0pt}\ \isaconst{Syntax{\isacharunderscore}{\kern0pt}Term{\isachardot}{\kern0pt}closed}\ {\isacharparenleft}{\kern0pt}\isavar{sR}\ \isabound{r}{\isacharparenright}{\kern0pt}{\isacharparenright}{\kern0pt}\ {\isasymand}\ {\isacharparenleft}{\kern0pt}{\isasymforall}\isabound{r}{\isachardot}{\kern0pt}\ \isaconst{rga{\isachardot}{\kern0pt}wft}\ {\isacharparenleft}{\kern0pt}\isavar{sR}\ \isabound{r}{\isacharparenright}{\kern0pt}{\isacharparenright}{\kern0pt}}%
}%
\SNIP{Hybrids-Paper-Statements:thm:sri-tab-axioms-def-0}{%
\isakeywordONE{thm}\isamarkupfalse%
\ sri{\isacharunderscore}{\kern0pt}tab{\isacharunderscore}{\kern0pt}axioms{\isacharunderscore}{\kern0pt}def%
\isanewline%
}%
\SNIP{Hybrids-Paper-Statements:thm:sri-tab-axioms-def-1}{%
\isa{\isaconst{sri{\isacharunderscore}{\kern0pt}tab{\isacharunderscore}{\kern0pt}axioms}\ \isavar{slt}\ \isavar{sR}\ \isavar{E}\ \isavar{ar}\ \isavar{lv}\ \isavar{ante}\ {\isasymequiv}\ {\isacharparenleft}{\kern0pt}{\isacharparenleft}{\kern0pt}{\isasymforall}\isabound{k}{\isachardot}{\kern0pt}\ \isabound{k}\ {\isasymin}\ \isavar{E}\ {\isasymlongrightarrow}\ {\isadigit{1}}{\isadigit{0}}\ {\isasymle}\ \isabound{k}{\isacharparenright}{\kern0pt}\ {\isasymand}\ {\isacharparenleft}{\kern0pt}{\isasymforall}\isabound{k}\ \isabound{ts}\ \isabound{{\isasymsigma}}{\isachardot}{\kern0pt}\ \isabound{k}\ {\isasymin}\ \isavar{E}\ {\isasymlongrightarrow}\ \isaconst{length}\ \isabound{ts}\ {\isacharequal}{\kern0pt}\ \isavar{ar}\ \isabound{k}\ {\isasymlongrightarrow}\ \isabound{{\isasymsigma}}\ {\isasymdownharpoonleft}\ \isavar{ante}\ \isabound{k}\ \isabound{ts}\ {\isacharequal}{\kern0pt}\ \isavar{ante}\ \isabound{k}\ {\isacharparenleft}{\kern0pt}\isaconst{map}\ {\isacharparenleft}{\kern0pt}{\isacharparenleft}{\kern0pt}{\isasymdownharpoonleft}{\isacharparenright}{\kern0pt}\ \isabound{{\isasymsigma}}{\isacharparenright}{\kern0pt}\ \isabound{ts}{\isacharparenright}{\kern0pt}{\isacharparenright}{\kern0pt}{\isacharparenright}{\kern0pt}\ {\isasymand}\ {\isacharparenleft}{\kern0pt}{\isasymforall}\isabound{k}\ \isabound{ts}{\isachardot}{\kern0pt}\ \isabound{k}\ {\isasymin}\ \isavar{E}\ {\isasymlongrightarrow}\ \isaconst{length}\ \isabound{ts}\ {\isacharequal}{\kern0pt}\ \isavar{ar}\ \isabound{k}\ {\isasymlongrightarrow}\ {\isacharparenleft}{\kern0pt}{\isasymforall}\isabound{t}{\isasymin}\isaconst{set}\ \isabound{ts}{\isachardot}{\kern0pt}\ \isaconst{rga{\isachardot}{\kern0pt}wftx}\ \isavar{E}\ \isabound{t}{\isacharparenright}{\kern0pt}\ {\isasymlongrightarrow}\ \isaconst{rga{\isachardot}{\kern0pt}wftx}\ \isavar{E}\ {\isacharparenleft}{\kern0pt}\isavar{ante}\ \isabound{k}\ \isabound{ts}{\isacharparenright}{\kern0pt}{\isacharparenright}{\kern0pt}\ {\isasymand}\ {\isacharparenleft}{\kern0pt}{\isasymforall}\isabound{k}\ \isabound{ns}{\isachardot}{\kern0pt}\ \isabound{k}\ {\isasymin}\ \isavar{E}\ {\isasymlongrightarrow}\ \isaconst{length}\ \isabound{ns}\ {\isacharequal}{\kern0pt}\ \isavar{ar}\ \isabound{k}\ {\isasymlongrightarrow}\ \isaconst{rga{\isachardot}{\kern0pt}sri{\isacharunderscore}{\kern0pt}gd}\ \isavar{slt}\ \isavar{sR}\ \isavar{E}\ \isavar{lv}\ \isavar{ar}\ {\isacharparenleft}{\kern0pt}\isavar{lv}\ \isabound{k}{\isacharparenright}{\kern0pt}\ {\isacharparenleft}{\kern0pt}if\ {\isadigit{0}}\ {\isacharless}{\kern0pt}\ \isavar{ar}\ \isabound{k}\ then\ \isaconst{hd}\ \isabound{ns}\ else\ {\isadigit{0}}{\isacharparenright}{\kern0pt}\ {\isacharbraceleft}{\kern0pt}{\isacharbraceright}{\kern0pt}\ {\isacharbraceleft}{\kern0pt}{\isacharbraceright}{\kern0pt}\ {\isacharparenleft}{\kern0pt}\isavar{ante}\ \isabound{k}\ {\isacharparenleft}{\kern0pt}\isaconst{map}\ \isaconst{rga{\isachardot}{\kern0pt}trm{\isacharunderscore}{\kern0pt}num}\ \isabound{ns}{\isacharparenright}{\kern0pt}{\isacharparenright}{\kern0pt}{\isacharparenright}{\kern0pt}\ {\isasymand}\ {\isacharparenleft}{\kern0pt}{\isasymforall}\isabound{k}{\isachardot}{\kern0pt}\ \isabound{k}\ {\isasymin}\ \isavar{E}\ {\isasymlongrightarrow}\ {\isadigit{0}}\ {\isacharless}{\kern0pt}\ \isavar{ar}\ \isabound{k}\ {\isasymlongrightarrow}\ \isaconst{wf{\isacharunderscore}{\kern0pt}on}\ \isactrlbold {\isasymnat}\ {\isacharbraceleft}{\kern0pt}{\isacharparenleft}{\kern0pt}\isabound{x}{\isacharcomma}{\kern0pt}\ \isabound{y}{\isacharparenright}{\kern0pt}{\isachardot}{\kern0pt}\ \isavar{slt}\ {\isacharparenleft}{\kern0pt}\isavar{lv}\ \isabound{k}{\isacharparenright}{\kern0pt}\ \isabound{x}\ \isabound{y}{\isacharbraceright}{\kern0pt}\ {\isasymor}\ {\isacharparenleft}{\kern0pt}{\isasymforall}\isabound{ts}{\isachardot}{\kern0pt}\ \isaconst{length}\ \isabound{ts}\ {\isacharequal}{\kern0pt}\ \isavar{ar}\ \isabound{k}\ {\isasymlongrightarrow}\ {\isacharparenleft}{\kern0pt}{\isasymexists}\isabound{{\isasympsi}}{\isachardot}{\kern0pt}\ \isavar{ante}\ \isabound{k}\ \isabound{ts}\ {\isacharequal}{\kern0pt}\ \isaconst{rga{\isachardot}{\kern0pt}trmAnd}\ {\isacharparenleft}{\kern0pt}\isaconst{rga{\isachardot}{\kern0pt}trmApp}\ {\isacharparenleft}{\kern0pt}\isaconst{rga{\isachardot}{\kern0pt}sri{\isacharunderscore}{\kern0pt}acc}\ {\isacharparenleft}{\kern0pt}\isavar{sR}\ {\isacharparenleft}{\kern0pt}\isavar{lv}\ \isabound{k}{\isacharparenright}{\kern0pt}{\isacharparenright}{\kern0pt}{\isacharparenright}{\kern0pt}\ {\isacharparenleft}{\kern0pt}\isaconst{hd}\ \isabound{ts}{\isacharparenright}{\kern0pt}{\isacharparenright}{\kern0pt}\ \isabound{{\isasympsi}}{\isacharparenright}{\kern0pt}{\isacharparenright}{\kern0pt}\ {\isasymor}\ {\isacharparenleft}{\kern0pt}{\isasymforall}\isabound{ns}{\isachardot}{\kern0pt}\ \isaconst{length}\ \isabound{ns}\ {\isacharequal}{\kern0pt}\ \isavar{ar}\ \isabound{k}\ {\isasymlongrightarrow}\ \isaconst{sri{\isacharunderscore}{\kern0pt}ok}\ \isavar{E}\ {\isacharparenleft}{\kern0pt}{\isasymlambda}\isabound{j}{\isachardot}{\kern0pt}\ \isavar{lv}\ \isabound{j}\ {\isacharless}{\kern0pt}\ \isavar{lv}\ \isabound{k}{\isacharparenright}{\kern0pt}\ {\isacharparenleft}{\kern0pt}\isavar{ante}\ \isabound{k}\ {\isacharparenleft}{\kern0pt}\isaconst{map}\ \isaconst{rga{\isachardot}{\kern0pt}trm{\isacharunderscore}{\kern0pt}num}\ \isabound{ns}{\isacharparenright}{\kern0pt}{\isacharparenright}{\kern0pt}{\isacharparenright}{\kern0pt}{\isacharparenright}{\kern0pt}}%
}%
\SNIP{Hybrids-Paper-Statements:thm:sri-ordv-def-0}{%
\isakeywordONE{thm}\isamarkupfalse%
\ sri{\isacharunderscore}{\kern0pt}ordv{\isacharunderscore}{\kern0pt}def%
\isanewline%
}%
\SNIP{Hybrids-Paper-Statements:thm:sri-ordv-def-1}{%
\isa{\isaconst{sri{\isacharunderscore}{\kern0pt}ordv}\ \isavar{slt}\ \isavar{sR}\ {\isasymequiv}\ \isaconst{sri{\isacharunderscore}{\kern0pt}ord}\ \isavar{sR}\ {\isasymand}\ \isaconst{sri{\isacharunderscore}{\kern0pt}ordv{\isacharunderscore}{\kern0pt}axioms}\ \isavar{slt}\ \isavar{sR}}%
}%
\SNIP{Hybrids-Paper-Statements:thm:sri-ordv-axioms-def-0}{%
\isakeywordONE{thm}\isamarkupfalse%
\ sri{\isacharunderscore}{\kern0pt}ordv{\isacharunderscore}{\kern0pt}axioms{\isacharunderscore}{\kern0pt}def%
\isanewline%
}%
\SNIP{Hybrids-Paper-Statements:thm:sri-ordv-axioms-def-1}{%
\isa{\isaconst{sri{\isacharunderscore}{\kern0pt}ordv{\isacharunderscore}{\kern0pt}axioms}\ \isavar{slt}\ \isavar{sR}\ {\isasymequiv}\ {\isacharparenleft}{\kern0pt}{\isacharparenleft}{\kern0pt}{\isasymforall}\isabound{r}\ \isabound{x}{\isachardot}{\kern0pt}\ {\isasymnot}\ \isavar{slt}\ \isabound{r}\ \isabound{x}\ \isabound{x}{\isacharparenright}{\kern0pt}\ {\isasymand}\ {\isacharparenleft}{\kern0pt}{\isasymforall}\isabound{r}\ \isabound{x}\ \isabound{y}\ \isabound{z}{\isachardot}{\kern0pt}\ \isavar{slt}\ \isabound{r}\ \isabound{x}\ \isabound{y}\ {\isasymlongrightarrow}\ \isavar{slt}\ \isabound{r}\ \isabound{y}\ \isabound{z}\ {\isasymlongrightarrow}\ \isavar{slt}\ \isabound{r}\ \isabound{x}\ \isabound{z}{\isacharparenright}{\kern0pt}{\isacharparenright}{\kern0pt}\ {\isasymand}\ {\isacharparenleft}{\kern0pt}{\isasymforall}\isabound{r}\ \isabound{x}\ \isabound{y}\ \isabound{z}{\isachardot}{\kern0pt}\ {\isasymnot}\ \isavar{slt}\ \isabound{r}\ \isabound{x}\ \isabound{y}\ {\isasymlongrightarrow}\ {\isasymnot}\ \isavar{slt}\ \isabound{r}\ \isabound{y}\ \isabound{z}\ {\isasymlongrightarrow}\ {\isasymnot}\ \isavar{slt}\ \isabound{r}\ \isabound{x}\ \isabound{z}{\isacharparenright}{\kern0pt}\ {\isasymand}\ {\isacharparenleft}{\kern0pt}{\isasymforall}\isabound{r}\ \isabound{x}{\isachardot}{\kern0pt}\ {\isasymnot}\ \isavar{slt}\ \isabound{r}\ \isabound{x}\ {\isadigit{0}}{\isacharparenright}{\kern0pt}\ {\isasymand}\ {\isacharparenleft}{\kern0pt}{\isasymforall}\isabound{r}\ \isabound{a}\ \isabound{b}{\isachardot}{\kern0pt}\ {\isasymexists}\isabound{s}{\isachardot}{\kern0pt}\ \isaconst{rga{\isachardot}{\kern0pt}wosr}\ \isabound{s}\ {\isacharparenleft}{\kern0pt}\isaconst{rga{\isachardot}{\kern0pt}trmApp}\ {\isacharparenleft}{\kern0pt}\isaconst{rga{\isachardot}{\kern0pt}trmApp}\ {\isacharparenleft}{\kern0pt}\isavar{sR}\ \isabound{r}{\isacharparenright}{\kern0pt}\ {\isacharparenleft}{\kern0pt}\isaconst{rga{\isachardot}{\kern0pt}trm{\isacharunderscore}{\kern0pt}num}\ \isabound{a}{\isacharparenright}{\kern0pt}{\isacharparenright}{\kern0pt}\ {\isacharparenleft}{\kern0pt}\isaconst{rga{\isachardot}{\kern0pt}trm{\isacharunderscore}{\kern0pt}num}\ \isabound{b}{\isacharparenright}{\kern0pt}{\isacharparenright}{\kern0pt}\ {\isasymlbrace}\isavar{slt}\ \isabound{r}\ \isabound{a}\ \isabound{b}{\isasymrbrace}{\isacharparenright}{\kern0pt}}%
}%
\SNIP{Hybrids-Paper-Statements:thm:sri-hostv-def-0}{%
\isakeywordONE{thm}\isamarkupfalse%
\ sri{\isacharunderscore}{\kern0pt}hostv{\isacharunderscore}{\kern0pt}def%
\isanewline%
}%
\SNIP{Hybrids-Paper-Statements:thm:sri-hostv-def-1}{%
\isa{\isaconst{sri{\isacharunderscore}{\kern0pt}hostv}\ \isavar{slt}\ \isavar{sR}\ \isavar{E}\ \isavar{ar}\ \isavar{lv}\ \isavar{ante}\ \isavar{X}\ {\isasymequiv}\ \isaconst{sri{\isacharunderscore}{\kern0pt}host}\ \isavar{slt}\ \isavar{sR}\ \isavar{E}\ \isavar{ar}\ \isavar{lv}\ \isavar{ante}\ \isavar{X}\ {\isasymand}\ \isaconst{sri{\isacharunderscore}{\kern0pt}ordv}\ \isavar{slt}\ \isavar{sR}}%
}%
\SNIP{Hybrids-Paper-Statements:thm:sri-mix-def-0}{%
\isakeywordONE{thm}\isamarkupfalse%
\ sri{\isacharunderscore}{\kern0pt}mix{\isacharunderscore}{\kern0pt}def%
\isanewline%
}%
\SNIP{Hybrids-Paper-Statements:thm:sri-mix-def-1}{%
\isa{\isaconst{sri{\isacharunderscore}{\kern0pt}mix}\ \isavar{P}\ \isavar{f}\ \isavar{g}\ \isavar{r}\ {\isacharequal}{\kern0pt}\ {\isacharparenleft}{\kern0pt}if\ \isavar{P}\ \isavar{r}\ then\ \isavar{f}\ \isavar{r}\ else\ \isavar{g}\ \isavar{r}{\isacharparenright}{\kern0pt}}%
}%
\SNIP{Hybrids-Paper-Statements:context:sri-host0-0}{%
\isakeywordONE{context}\isamarkupfalse%
\ sri{\isacharunderscore}{\kern0pt}host{\isadigit{0}}%
}%
\SNIP{Hybrids-Paper-Statements:thm:sri-ir-I-0}{%
\isakeywordONE{thm}\isamarkupfalse%
\ sri{\isacharunderscore}{\kern0pt}ir{\isacharunderscore}{\kern0pt}I%
\isanewline%
}%
\SNIP{Hybrids-Paper-Statements:thm:sri-ir-I-1}{%
\isa{{\isasymlbrakk}\isavar{k}\ {\isasymin}\ \isafree{E}{\isacharsemicolon}{\kern0pt}\ \isaconst{length}\ \isavar{ts}\ {\isacharequal}{\kern0pt}\ \isafree{ar}\ \isavar{k}{\isacharsemicolon}{\kern0pt}\ {\isasymforall}\isabound{t}{\isasymin}\isaconst{set}\ \isavar{ts}{\isachardot}{\kern0pt}\ \isavar{{\isasymGamma}}\ {\isasymturnstile}\ \isabound{t}\ \isactrlbold N{\isacharsemicolon}{\kern0pt}\ \isafree{ante}\ \isavar{k}\ \isavar{ts}\ {\isasymtriangleright}\ \isavar{{\isasymGamma}}\ {\isasymturnstile}\ \isavar{b}{\isasymrbrakk}\ {\isasymLongrightarrow}\ \isavar{{\isasymGamma}}\ {\isasymturnstile}\ \isaconst{sri{\isacharunderscore}{\kern0pt}F}\ \isavar{k}\ \isavar{ts}\ \isavar{b}}%
}%
\SNIP{Hybrids-Paper-Statements:thm:sri-complete-open-0}{%
\isakeywordONE{thm}\isamarkupfalse%
\ sri{\isacharunderscore}{\kern0pt}complete{\isacharunderscore}{\kern0pt}open%
\isanewline%
}%
\SNIP{Hybrids-Paper-Statements:thm:sri-complete-open-1}{%
\isa{{\isasymlbrakk}\isaconst{wftx}\ \isafree{E}\ \isavar{c}{\isacharsemicolon}{\kern0pt}\ \isaconst{rko}\ \isavar{L}\ \isavar{Kp}\ \isavar{s}\ \isavar{c}\ {\isasymlbrace}\isaconst{True}{\isasymrbrace}{\isasymrbrakk}\ {\isasymLongrightarrow}\ {\isasymemptyset}\ {\isasymturnstile}\ \isavar{c}}%
}%
\SNIP{Hybrids-Paper-Statements:context:sri-host-0}{%
\isakeywordONE{context}\isamarkupfalse%
\ sri{\isacharunderscore}{\kern0pt}host%
}%
\SNIP{Hybrids-Paper-Statements:thm:sri-ir-E-0}{%
\isakeywordONE{thm}\isamarkupfalse%
\ sri{\isacharunderscore}{\kern0pt}ir{\isacharunderscore}{\kern0pt}E%
\isanewline%
}%
\SNIP{Hybrids-Paper-Statements:thm:sri-ir-E-1}{%
\isa{{\isasymlbrakk}\isavar{k}\ {\isasymin}\ \isafree{E}{\isacharsemicolon}{\kern0pt}\ \isaconst{length}\ \isavar{ts}\ {\isacharequal}{\kern0pt}\ \isafree{ar}\ \isavar{k}{\isacharsemicolon}{\kern0pt}\ \isavar{{\isasymGamma}}\ {\isasymturnstile}\ \isaconst{sri{\isacharunderscore}{\kern0pt}F}\ \isavar{k}\ \isavar{ts}\ \isavar{b}{\isacharsemicolon}{\kern0pt}\ \isavar{{\isasymGamma}}\ {\isasymturnstile}\ \isafree{ante}\ \isavar{k}\ \isavar{ts}{\isasymrbrakk}\ {\isasymLongrightarrow}\ \isavar{{\isasymGamma}}\ {\isasymturnstile}\ \isavar{b}}%
}%
\SNIP{Hybrids-Paper-Statements:thm:sri-clause-I-0}{%
\isakeywordONE{thm}\isamarkupfalse%
\ sri{\isacharunderscore}{\kern0pt}clause{\isacharunderscore}{\kern0pt}I%
\isanewline%
}%
\SNIP{Hybrids-Paper-Statements:thm:sri-clause-I-1}{%
\isa{{\isasymlbrakk}\isavar{k}\ {\isasymin}\ \isafree{E}{\isacharsemicolon}{\kern0pt}\ \isavar{Kp}\ \isavar{k}{\isacharsemicolon}{\kern0pt}\ \isaconst{length}\ \isavar{ts}\ {\isacharequal}{\kern0pt}\ \isafree{ar}\ \isavar{k}{\isacharsemicolon}{\kern0pt}\ \isaconst{list{\isacharunderscore}{\kern0pt}all{\isadigit{2}}}\ {\isacharparenleft}{\kern0pt}{\isasymlambda}\isabound{t}\ \isabound{n}{\isachardot}{\kern0pt}\ {\isasymexists}\isabound{s}{\isachardot}{\kern0pt}\ \isaconst{rko}\ \isavar{L}\ \isavar{Kp}\ \isabound{s}\ \isabound{t}\ \isabound{n}{\isacharparenright}{\kern0pt}\ \isavar{ts}\ \isavar{ns}{\isacharsemicolon}{\kern0pt}\ {\isacharbraceleft}{\kern0pt}{\isacharbar}{\kern0pt}\isafree{ante}\ \isavar{k}\ {\isacharparenleft}{\kern0pt}\isaconst{map}\ \isaconst{trm{\isacharunderscore}{\kern0pt}num}\ \isavar{ns}{\isacharparenright}{\kern0pt}{\isacharbar}{\kern0pt}{\isacharbraceright}{\kern0pt}\ {\isasymturnstile}\ \isavar{b}{\isacharsemicolon}{\kern0pt}\ \isavar{L}\ {\isacharparenleft}{\kern0pt}\isafree{lv}\ \isavar{k}{\isacharparenright}{\kern0pt}\ {\isacharparenleft}{\kern0pt}\isafree{ante}\ \isavar{k}\ {\isacharparenleft}{\kern0pt}\isaconst{map}\ \isaconst{trm{\isacharunderscore}{\kern0pt}num}\ \isavar{ns}{\isacharparenright}{\kern0pt}{\isacharparenright}{\kern0pt}\ {\isasymlongrightarrow}\ {\isacharparenleft}{\kern0pt}{\isasymexists}\isabound{s}{\isachardot}{\kern0pt}\ \isaconst{rko}\ \isavar{L}\ \isavar{Kp}\ \isabound{s}\ \isavar{b}\ {\isasymlbrace}\isaconst{True}{\isasymrbrace}{\isacharparenright}{\kern0pt}{\isasymrbrakk}\ {\isasymLongrightarrow}\ {\isasymexists}\isabound{s}{\isachardot}{\kern0pt}\ \isaconst{rko}\ \isavar{L}\ \isavar{Kp}\ \isabound{s}\ {\isacharparenleft}{\kern0pt}\isaconst{sri{\isacharunderscore}{\kern0pt}F}\ \isavar{k}\ \isavar{ts}\ \isavar{b}{\isacharparenright}{\kern0pt}\ {\isasymlbrace}\isaconst{True}{\isasymrbrace}}%
}%
\SNIP{Hybrids-Paper-Statements:thm:sri-clause-E-0}{%
\isakeywordONE{thm}\isamarkupfalse%
\ sri{\isacharunderscore}{\kern0pt}clause{\isacharunderscore}{\kern0pt}E%
\isanewline%
}%
\SNIP{Hybrids-Paper-Statements:thm:sri-clause-E-1}{%
\isa{{\isasymlbrakk}\isavar{k}\ {\isasymin}\ \isafree{E}{\isacharsemicolon}{\kern0pt}\ \isaconst{rko}\ \isavar{L}\ \isavar{Kp}\ \isavar{s}\ {\isacharparenleft}{\kern0pt}\isaconst{sri{\isacharunderscore}{\kern0pt}F}\ \isavar{k}\ \isavar{ts}\ \isavar{b}{\isacharparenright}{\kern0pt}\ {\isasymlbrace}\isaconst{True}{\isasymrbrace}{\isasymrbrakk}\ {\isasymLongrightarrow}\ {\isasymexists}\isabound{ns}{\isachardot}{\kern0pt}\ \isaconst{length}\ \isavar{ts}\ {\isacharequal}{\kern0pt}\ \isafree{ar}\ \isavar{k}\ {\isasymand}\ \isaconst{list{\isacharunderscore}{\kern0pt}all{\isadigit{2}}}\ {\isacharparenleft}{\kern0pt}{\isasymlambda}\isabound{t}\ \isabound{n}{\isachardot}{\kern0pt}\ {\isasymexists}\isabound{s}{\isachardot}{\kern0pt}\ \isaconst{rko}\ \isavar{L}\ \isavar{Kp}\ \isabound{s}\ \isabound{t}\ \isabound{n}{\isacharparenright}{\kern0pt}\ \isavar{ts}\ \isabound{ns}\ {\isasymand}\ {\isacharbraceleft}{\kern0pt}{\isacharbar}{\kern0pt}\isafree{ante}\ \isavar{k}\ {\isacharparenleft}{\kern0pt}\isaconst{map}\ \isaconst{trm{\isacharunderscore}{\kern0pt}num}\ \isabound{ns}{\isacharparenright}{\kern0pt}{\isacharbar}{\kern0pt}{\isacharbraceright}{\kern0pt}\ {\isasymturnstile}\ \isavar{b}\ {\isasymand}\ {\isacharparenleft}{\kern0pt}\isavar{L}\ {\isacharparenleft}{\kern0pt}\isafree{lv}\ \isavar{k}{\isacharparenright}{\kern0pt}\ {\isacharparenleft}{\kern0pt}\isafree{ante}\ \isavar{k}\ {\isacharparenleft}{\kern0pt}\isaconst{map}\ \isaconst{trm{\isacharunderscore}{\kern0pt}num}\ \isabound{ns}{\isacharparenright}{\kern0pt}{\isacharparenright}{\kern0pt}\ {\isasymlongrightarrow}\ {\isacharparenleft}{\kern0pt}{\isasymexists}\isabound{s}{\isachardot}{\kern0pt}\ \isaconst{rko}\ \isavar{L}\ \isavar{Kp}\ \isabound{s}\ \isavar{b}\ {\isasymlbrace}\isaconst{True}{\isasymrbrace}{\isacharparenright}{\kern0pt}{\isacharparenright}{\kern0pt}}%
}%
\SNIP{Hybrids-Paper-Statements:thm:sri-L-def-0}{%
\isakeywordONE{thm}\isamarkupfalse%
\ sri{\isacharunderscore}{\kern0pt}L{\isacharunderscore}{\kern0pt}def%
\isanewline%
}%
\SNIP{Hybrids-Paper-Statements:thm:sri-L-def-1}{%
\isa{\isaconst{sri{\isacharunderscore}{\kern0pt}L}\ \isavar{r}\ \isavar{{\isasympsi}}\ {\isasymequiv}\ \isaconst{sri{\isacharunderscore}{\kern0pt}T}\ {\isacharparenleft}{\kern0pt}\isavar{r}{\isacharcomma}{\kern0pt}\ \isaconst{sri{\isacharunderscore}{\kern0pt}lev}\ \isavar{r}\ \isavar{{\isasympsi}}{\isacharparenright}{\kern0pt}\ \isavar{{\isasympsi}}}%
}%
\SNIP{Hybrids-Paper-Statements:thm:sri-cfix-no-value-0}{%
\isakeywordONE{thm}\isamarkupfalse%
\ sri{\isacharunderscore}{\kern0pt}cfix{\isacharunderscore}{\kern0pt}no{\isacharunderscore}{\kern0pt}value%
\isanewline%
}%
\SNIP{Hybrids-Paper-Statements:thm:sri-cfix-no-value-1}{%
\isa{{\isasymlbrakk}\isavar{k}\ {\isasymin}\ \isafree{E}{\isacharsemicolon}{\kern0pt}\ \isafree{ar}\ \isavar{k}\ {\isacharequal}{\kern0pt}\ {\isadigit{1}}{\isasymrbrakk}\ {\isasymLongrightarrow}\ {\isasymnot}\ \isaconst{rko}\ \isavar{L}\ \isavar{Kp}\ \isavar{s}\ {\isacharparenleft}{\kern0pt}\isaconst{sri{\isacharunderscore}{\kern0pt}cfix}\ \isavar{k}{\isacharparenright}{\kern0pt}\ \isavar{r}}%
}%
\SNIP{Hybrids-Paper-Statements:thm:sri-sv-def-0}{%
\isakeywordONE{thm}\isamarkupfalse%
\ sri{\isacharunderscore}{\kern0pt}sv{\isacharunderscore}{\kern0pt}def%
\isanewline%
}%
\SNIP{Hybrids-Paper-Statements:thm:sri-sv-def-1}{%
\isa{\isaconst{sri{\isacharunderscore}{\kern0pt}sv}\ \isavar{k}\ \isavar{ns}\ {\isacharequal}{\kern0pt}\ {\isacharparenleft}{\kern0pt}if\ {\isadigit{0}}\ {\isacharless}{\kern0pt}\ \isafree{ar}\ \isavar{k}\ then\ \isaconst{hd}\ \isavar{ns}\ else\ {\isadigit{0}}{\isacharparenright}{\kern0pt}}%
}%
\SNIP{Hybrids-Paper-Statements:thm:sri-ante-gd-0}{%
\isakeywordONE{thm}\isamarkupfalse%
\ sri{\isacharunderscore}{\kern0pt}ante{\isacharunderscore}{\kern0pt}gd%
\isanewline%
}%
\SNIP{Hybrids-Paper-Statements:thm:sri-ante-gd-1}{%
\isa{{\isasymlbrakk}\isavar{k}\ {\isasymin}\ \isafree{E}{\isacharsemicolon}{\kern0pt}\ \isaconst{length}\ \isavar{ns}\ {\isacharequal}{\kern0pt}\ \isafree{ar}\ \isavar{k}{\isasymrbrakk}\ {\isasymLongrightarrow}\ \isaconst{sri{\isacharunderscore}{\kern0pt}gd}\ \isafree{slt}\ \isafree{sR}\ \isafree{E}\ \isafree{lv}\ \isafree{ar}\ {\isacharparenleft}{\kern0pt}\isafree{lv}\ \isavar{k}{\isacharparenright}{\kern0pt}\ {\isacharparenleft}{\kern0pt}\isaconst{sri{\isacharunderscore}{\kern0pt}sv}\ \isavar{k}\ \isavar{ns}{\isacharparenright}{\kern0pt}\ {\isacharbraceleft}{\kern0pt}{\isacharbraceright}{\kern0pt}\ {\isacharbraceleft}{\kern0pt}{\isacharbraceright}{\kern0pt}\ {\isacharparenleft}{\kern0pt}\isafree{ante}\ \isavar{k}\ {\isacharparenleft}{\kern0pt}\isaconst{map}\ \isaconst{trm{\isacharunderscore}{\kern0pt}num}\ \isavar{ns}{\isacharparenright}{\kern0pt}{\isacharparenright}{\kern0pt}}%
}%
\SNIP{Hybrids-Paper-Statements:thm:sri-lev-def-0}{%
\isakeywordONE{thm}\isamarkupfalse%
\ sri{\isacharunderscore}{\kern0pt}lev{\isacharunderscore}{\kern0pt}def%
\isanewline%
}%
\SNIP{Hybrids-Paper-Statements:thm:sri-lev-def-1}{%
\isa{\isaconst{sri{\isacharunderscore}{\kern0pt}lev}\ \isavar{r}\ \isavar{{\isasympsi}}\ {\isacharequal}{\kern0pt}\ {\isacharparenleft}{\kern0pt}if\ \isaconst{sri{\isacharunderscore}{\kern0pt}mins}\ \isavar{r}\ \isavar{{\isasympsi}}\ {\isasymnoteq}\ {\isacharbraceleft}{\kern0pt}{\isacharbraceright}{\kern0pt}\ then\ LEAST\ \isabound{n}{\isachardot}{\kern0pt}\ \isabound{n}\ {\isasymin}\ \isaconst{sri{\isacharunderscore}{\kern0pt}mins}\ \isavar{r}\ \isavar{{\isasympsi}}\ else\ if\ \isaconst{sri{\isacharunderscore}{\kern0pt}slots}\ \isavar{r}\ \isavar{{\isasympsi}}\ {\isasymnoteq}\ {\isacharbraceleft}{\kern0pt}{\isacharbraceright}{\kern0pt}\ then\ LEAST\ \isabound{n}{\isachardot}{\kern0pt}\ \isabound{n}\ {\isasymin}\ \isaconst{sri{\isacharunderscore}{\kern0pt}slots}\ \isavar{r}\ \isavar{{\isasympsi}}\ else\ {\isadigit{0}}{\isacharparenright}{\kern0pt}}%
}%
\SNIP{Hybrids-Paper-Statements:thm:sri-T-unf-0}{%
\isakeywordONE{thm}\isamarkupfalse%
\ sri{\isacharunderscore}{\kern0pt}T{\isacharunderscore}{\kern0pt}unf%
\isanewline%
}%
\SNIP{Hybrids-Paper-Statements:thm:sri-T-unf-1}{%
\isa{\isaconst{sri{\isacharunderscore}{\kern0pt}T}\ \isavar{lam}\ \isavar{{\isasympsi}}\ {\isacharequal}{\kern0pt}\ {\isacharparenleft}{\kern0pt}{\isasymexists}\isabound{s}{\isachardot}{\kern0pt}\ \isaconst{rko}\ {\isacharparenleft}{\kern0pt}\isaconst{sri{\isacharunderscore}{\kern0pt}Lat}\ \isavar{lam}{\isacharparenright}{\kern0pt}\ {\isacharparenleft}{\kern0pt}{\isasymlambda}\isabound{j}{\isachardot}{\kern0pt}\ \isafree{lv}\ \isabound{j}\ {\isasymle}\ \isaconst{fst}\ \isavar{lam}{\isacharparenright}{\kern0pt}\ \isabound{s}\ \isavar{{\isasympsi}}\ {\isasymlbrace}\isaconst{True}{\isasymrbrace}{\isacharparenright}{\kern0pt}}%
}%
\SNIP{Hybrids-Paper-Statements:thm:sri-LO-def-0}{%
\isakeywordONE{thm}\isamarkupfalse%
\ sri{\isacharunderscore}{\kern0pt}LO{\isacharunderscore}{\kern0pt}def%
\isanewline%
}%
\SNIP{Hybrids-Paper-Statements:thm:sri-LO-def-1}{%
\isa{\isaconst{sri{\isacharunderscore}{\kern0pt}LO}\ \isavar{l}\ {\isasymequiv}\ \isaconst{sri{\isacharunderscore}{\kern0pt}TfO}\ {\isacharparenleft}{\kern0pt}\isaconst{Suc}\ \isavar{l}{\isacharparenright}{\kern0pt}\ \isavar{l}}%
}%
\SNIP{Hybrids-Paper-Statements:thm:sri-slots-def-0}{%
\isakeywordONE{thm}\isamarkupfalse%
\ sri{\isacharunderscore}{\kern0pt}slots{\isacharunderscore}{\kern0pt}def%
\isanewline%
}%
\SNIP{Hybrids-Paper-Statements:thm:sri-slots-def-1}{%
\isa{\isaconst{sri{\isacharunderscore}{\kern0pt}slots}\ \isavar{r}\ \isavar{{\isasympsi}}\ {\isacharequal}{\kern0pt}\ {\isacharbraceleft}{\kern0pt}\isabound{n}{\isachardot}{\kern0pt}\ {\isasymexists}\isabound{k}\ \isabound{ns}{\isachardot}{\kern0pt}\ \isaconst{sri{\isacharunderscore}{\kern0pt}node}\ \isavar{r}\ \isavar{{\isasympsi}}\ \isabound{k}\ \isabound{ns}\ {\isasymand}\ \isaconst{sri{\isacharunderscore}{\kern0pt}sv}\ \isabound{k}\ \isabound{ns}\ {\isacharequal}{\kern0pt}\ \isabound{n}{\isacharbraceright}{\kern0pt}}%
}%
\SNIP{Hybrids-Paper-Statements:thm:sri-mins-def-0}{%
\isakeywordONE{thm}\isamarkupfalse%
\ sri{\isacharunderscore}{\kern0pt}mins{\isacharunderscore}{\kern0pt}def%
\isanewline%
}%
\SNIP{Hybrids-Paper-Statements:thm:sri-mins-def-1}{%
\isa{\isaconst{sri{\isacharunderscore}{\kern0pt}mins}\ \isavar{r}\ \isavar{{\isasympsi}}\ {\isacharequal}{\kern0pt}\ {\isacharbraceleft}{\kern0pt}\isabound{n}\ {\isasymin}\ \isaconst{sri{\isacharunderscore}{\kern0pt}slots}\ \isavar{r}\ \isavar{{\isasympsi}}{\isachardot}{\kern0pt}\ {\isasymforall}\isabound{m}{\isasymin}\isaconst{sri{\isacharunderscore}{\kern0pt}slots}\ \isavar{r}\ \isavar{{\isasympsi}}{\isachardot}{\kern0pt}\ {\isasymnot}\ \isafree{slt}\ \isavar{r}\ \isabound{m}\ \isabound{n}{\isacharbraceright}{\kern0pt}}%
}%
\SNIP{Hybrids-Paper-Statements:thm:sri-lev-min-0}{%
\isakeywordONE{thm}\isamarkupfalse%
\ sri{\isacharunderscore}{\kern0pt}lev{\isacharunderscore}{\kern0pt}min%
\isanewline%
}%
\SNIP{Hybrids-Paper-Statements:thm:sri-lev-min-1}{%
\isa{{\isasymlbrakk}\isaconst{sri{\isacharunderscore}{\kern0pt}node}\ \isavar{r}\ \isavar{{\isasympsi}}\ \isavar{k}\ \isavar{ns}{\isacharsemicolon}{\kern0pt}\ \isaconst{sri{\isacharunderscore}{\kern0pt}sv}\ \isavar{k}\ \isavar{ns}\ {\isasymin}\ \isaconst{sri{\isacharunderscore}{\kern0pt}accs}\ \isavar{r}{\isacharsemicolon}{\kern0pt}\ \isavar{m}\ {\isasymin}\ \isaconst{sri{\isacharunderscore}{\kern0pt}slots}\ \isavar{r}\ \isavar{{\isasympsi}}{\isasymrbrakk}\ {\isasymLongrightarrow}\ {\isasymnot}\ \isafree{slt}\ \isavar{r}\ \isavar{m}\ {\isacharparenleft}{\kern0pt}\isaconst{sri{\isacharunderscore}{\kern0pt}lev}\ \isavar{r}\ \isavar{{\isasympsi}}{\isacharparenright}{\kern0pt}}%
}%
\SNIP{Hybrids-Paper-Statements:thm:sri-lev-num-0}{%
\isakeywordONE{thm}\isamarkupfalse%
\ sri{\isacharunderscore}{\kern0pt}lev{\isacharunderscore}{\kern0pt}num%
\isanewline%
}%
\SNIP{Hybrids-Paper-Statements:thm:sri-lev-num-1}{%
\isa{{\isacharparenleft}{\kern0pt}{\isasymAnd}\isabound{r}{\isachardot}{\kern0pt}\ \isafree{slt}\ \isabound{r}\ {\isacharequal}{\kern0pt}\ {\isacharparenleft}{\kern0pt}{\isacharless}{\kern0pt}{\isacharparenright}{\kern0pt}{\isacharparenright}{\kern0pt}\ {\isasymLongrightarrow}\ \isaconst{sri{\isacharunderscore}{\kern0pt}lev}\ \isavar{r}\ \isavar{{\isasympsi}}\ {\isacharequal}{\kern0pt}\ {\isacharparenleft}{\kern0pt}if\ {\isasymexists}\isabound{k}\ \isabound{ns}{\isachardot}{\kern0pt}\ \isaconst{sri{\isacharunderscore}{\kern0pt}node}\ \isavar{r}\ \isavar{{\isasympsi}}\ \isabound{k}\ \isabound{ns}\ then\ LEAST\ \isabound{n}{\isachardot}{\kern0pt}\ {\isasymexists}\isabound{k}\ \isabound{ns}{\isachardot}{\kern0pt}\ \isaconst{sri{\isacharunderscore}{\kern0pt}node}\ \isavar{r}\ \isavar{{\isasympsi}}\ \isabound{k}\ \isabound{ns}\ {\isasymand}\ \isaconst{sri{\isacharunderscore}{\kern0pt}sv}\ \isabound{k}\ \isabound{ns}\ {\isacharequal}{\kern0pt}\ \isabound{n}\ else\ {\isadigit{0}}{\isacharparenright}{\kern0pt}}%
}%
\SNIP{Hybrids-Paper-Statements:thm:sri-lev-le-num-0}{%
\isakeywordONE{thm}\isamarkupfalse%
\ sri{\isacharunderscore}{\kern0pt}lev{\isacharunderscore}{\kern0pt}le{\isacharunderscore}{\kern0pt}num%
\isanewline%
}%
\SNIP{Hybrids-Paper-Statements:thm:sri-lev-le-num-1}{%
\isa{{\isasymlbrakk}{\isasymAnd}\isabound{r}{\isachardot}{\kern0pt}\ \isafree{slt}\ \isabound{r}\ {\isacharequal}{\kern0pt}\ {\isacharparenleft}{\kern0pt}{\isacharless}{\kern0pt}{\isacharparenright}{\kern0pt}{\isacharsemicolon}{\kern0pt}\ \isaconst{sri{\isacharunderscore}{\kern0pt}node}\ \isavar{r}\ \isavar{{\isasympsi}}\ \isavar{k}\ \isavar{ns}{\isasymrbrakk}\ {\isasymLongrightarrow}\ \isaconst{sri{\isacharunderscore}{\kern0pt}lev}\ \isavar{r}\ \isavar{{\isasympsi}}\ {\isasymle}\ \isaconst{sri{\isacharunderscore}{\kern0pt}sv}\ \isavar{k}\ \isavar{ns}}%
}%
\SNIP{Hybrids-Paper-Statements:thm:sri-rga-value-0}{%
\isakeywordONE{thm}\isamarkupfalse%
\ sri{\isacharunderscore}{\kern0pt}rga{\isacharunderscore}{\kern0pt}value%
\isanewline%
}%
\SNIP{Hybrids-Paper-Statements:thm:sri-rga-value-1}{%
\isa{\isaconst{wosr}\ \isavar{s}\ \isavar{t}\ \isavar{r}\ {\isasymLongrightarrow}\ {\isasymexists}\isabound{s{\isacharprime}{\kern0pt}}{\isachardot}{\kern0pt}\ \isaconst{rko}\ \isavar{L}\ \isavar{Kp}\ \isabound{s{\isacharprime}{\kern0pt}}\ \isavar{t}\ \isavar{r}}%
}%
\SNIP{Hybrids-Paper-Statements:thm:sri-acc-true-0}{%
\isakeywordONE{thm}\isamarkupfalse%
\ sri{\isacharunderscore}{\kern0pt}acc{\isacharunderscore}{\kern0pt}true%
\isanewline%
}%
\SNIP{Hybrids-Paper-Statements:thm:sri-acc-true-1}{%
\isa{{\isasymlbrakk}\isaconst{Syntax{\isacharunderscore}{\kern0pt}Term{\isachardot}{\kern0pt}closed}\ \isavar{Q}{\isacharsemicolon}{\kern0pt}\ {\isasymAnd}\isabound{n}\ \isabound{a}{\isachardot}{\kern0pt}\ {\isasymexists}\isabound{s}{\isachardot}{\kern0pt}\ \isaconst{rko}\ \isavar{L}\ \isavar{Kp}\ \isabound{s}\ {\isacharparenleft}{\kern0pt}\isavar{Q}\ \isactrlbold {\isasymcdot}\ {\isacharparenleft}{\kern0pt}\isactrlbold n\isabound{n}{\isacharparenright}{\kern0pt}\ \isactrlbold {\isasymcdot}\ {\isacharparenleft}{\kern0pt}\isactrlbold n\isabound{a}{\isacharparenright}{\kern0pt}{\isacharparenright}{\kern0pt}\ {\isasymlbrace}\isavar{rel}\ \isabound{n}\ \isabound{a}{\isasymrbrace}{\isacharsemicolon}{\kern0pt}\ \isaconst{rko}\ \isavar{L}\ \isavar{Kp}\ \isavar{s}\ {\isacharparenleft}{\kern0pt}\isaconst{sri{\isacharunderscore}{\kern0pt}acc}\ \isavar{Q}\ \isactrlbold {\isasymcdot}\ {\isacharparenleft}{\kern0pt}\isactrlbold n\isavar{a}{\isacharparenright}{\kern0pt}{\isacharparenright}{\kern0pt}\ {\isasymlbrace}\isaconst{True}{\isasymrbrace}{\isasymrbrakk}\ {\isasymLongrightarrow}\ \isavar{a}\ {\isasymin}\ \isaconst{Wellfounded{\isachardot}{\kern0pt}acc}\ {\isacharbraceleft}{\kern0pt}{\isacharparenleft}{\kern0pt}\isabound{x}{\isacharcomma}{\kern0pt}\ \isabound{y}{\isacharparenright}{\kern0pt}{\isachardot}{\kern0pt}\ \isavar{rel}\ \isabound{x}\ \isabound{y}{\isacharbraceright}{\kern0pt}}%
}%
\SNIP{Hybrids-Paper-Statements:context:rga+1-0}{%
\isakeywordONE{context}\isamarkupfalse%
\ rga%
}%
\SNIP{Hybrids-Paper-Statements:thm:sri-empty-eq-0}{%
\isakeywordONE{thm}\isamarkupfalse%
\ sri{\isacharunderscore}{\kern0pt}empty{\isacharunderscore}{\kern0pt}eq%
\isanewline%
}%
\SNIP{Hybrids-Paper-Statements:thm:sri-empty-eq-1}{%
\isa{\isaconst{sri{\isacharunderscore}{\kern0pt}host{\isachardot}{\kern0pt}sri{\isacharunderscore}{\kern0pt}derives}\ {\isacharbraceleft}{\kern0pt}{\isacharbraceright}{\kern0pt}\ \isavar{ar}\ \isavar{ante}\ \isaconst{sri{\isacharunderscore}{\kern0pt}noX}\ {\isacharparenleft}{\kern0pt}{\isasymlambda}{\isacharunderscore}{\kern0pt}\ {\isacharunderscore}{\kern0pt}{\isachardot}{\kern0pt}\ {\isacharbrackleft}{\kern0pt}{\isacharbrackright}{\kern0pt}{\isacharparenright}{\kern0pt}\ {\isacharequal}{\kern0pt}\ \isaconst{derives}\isasep\isanewline%
}%
\SNIP{Hybrids-Paper-Statements:thm:sri-empty-eq-2}{%
\isaconst{prf{\isacharunderscore}{\kern0pt}derives{\isachardot}{\kern0pt}entails}\ {\isacharparenleft}{\kern0pt}\isaconst{sri{\isacharunderscore}{\kern0pt}host{\isachardot}{\kern0pt}sri{\isacharunderscore}{\kern0pt}derives}\ {\isacharbraceleft}{\kern0pt}{\isacharbraceright}{\kern0pt}\ \isavar{ar}\ \isavar{ante}\ \isaconst{sri{\isacharunderscore}{\kern0pt}noX}\ {\isacharparenleft}{\kern0pt}{\isasymlambda}{\isacharunderscore}{\kern0pt}\ {\isacharunderscore}{\kern0pt}{\isachardot}{\kern0pt}\ {\isacharbrackleft}{\kern0pt}{\isacharbrackright}{\kern0pt}{\isacharparenright}{\kern0pt}{\isacharparenright}{\kern0pt}\ {\isacharequal}{\kern0pt}\ {\isacharparenleft}{\kern0pt}{\isasymturnstile}{\isacharparenright}{\kern0pt}\isasep\isanewline%
}%
\SNIP{Hybrids-Paper-Statements:thm:sri-empty-eq-3}{%
\isaconst{sri{\isacharunderscore}{\kern0pt}host{\isachardot}{\kern0pt}rko}\ {\isacharbraceleft}{\kern0pt}{\isacharbraceright}{\kern0pt}\ \isavar{ar}\ \isavar{lv}\ \isavar{ante}\ \isaconst{sri{\isacharunderscore}{\kern0pt}noX}\ {\isacharparenleft}{\kern0pt}{\isasymlambda}{\isacharunderscore}{\kern0pt}\ {\isacharunderscore}{\kern0pt}{\isachardot}{\kern0pt}\ {\isacharbrackleft}{\kern0pt}{\isacharbrackright}{\kern0pt}{\isacharparenright}{\kern0pt}\ \isavar{L}\ \isavar{Kp}\ {\isacharequal}{\kern0pt}\ \isaconst{gsem{\isachardot}{\kern0pt}gwosr}\ \isaconst{derives}\isasep\isanewline%
}%
\SNIP{Hybrids-Paper-Statements:thm:sri-empty-eq-4}{%
\isaconst{sri{\isacharunderscore}{\kern0pt}host{\isachardot}{\kern0pt}rkh}\ {\isacharbraceleft}{\kern0pt}{\isacharbraceright}{\kern0pt}\ \isavar{ar}\ \isavar{lv}\ \isavar{ante}\ \isaconst{sri{\isacharunderscore}{\kern0pt}noX}\ {\isacharparenleft}{\kern0pt}{\isasymlambda}{\isacharunderscore}{\kern0pt}\ {\isacharunderscore}{\kern0pt}{\isachardot}{\kern0pt}\ {\isacharbrackleft}{\kern0pt}{\isacharbrackright}{\kern0pt}{\isacharparenright}{\kern0pt}\ \isavar{L}\ \isavar{Kp}\ \isavar{s}\ \isavar{t}\ {\isacharparenleft}{\kern0pt}\isaconst{rkhR}\ \isavar{w}{\isacharparenright}{\kern0pt}\ {\isacharequal}{\kern0pt}\ \isaconst{gsem{\isachardot}{\kern0pt}gwhev}\ \isaconst{derives}\ \isavar{s}\ \isavar{t}\ \isavar{w}\isasep\isanewline%
}%
\SNIP{Hybrids-Paper-Statements:thm:sri-empty-eq-5}{%
{\isasymnot}\ \isaconst{sri{\isacharunderscore}{\kern0pt}host{\isachardot}{\kern0pt}rkh}\ {\isacharbraceleft}{\kern0pt}{\isacharbraceright}{\kern0pt}\ \isavar{ar}\ \isavar{lv}\ \isavar{ante}\ \isaconst{sri{\isacharunderscore}{\kern0pt}noX}\ {\isacharparenleft}{\kern0pt}{\isasymlambda}{\isacharunderscore}{\kern0pt}\ {\isacharunderscore}{\kern0pt}{\isachardot}{\kern0pt}\ {\isacharbrackleft}{\kern0pt}{\isacharbrackright}{\kern0pt}{\isacharparenright}{\kern0pt}\ \isavar{L}\ \isavar{Kp}\ \isavar{s}\ \isavar{t}\ {\isacharparenleft}{\kern0pt}\isaconst{rkhI}\ \isavar{k}\ \isavar{ts}{\isacharparenright}{\kern0pt}\isasep\isanewline%
}%
\SNIP{Hybrids-Paper-Statements:thm:sri-empty-eq-6}{%
\isaconst{sri{\isacharunderscore}{\kern0pt}host{\isachardot}{\kern0pt}rko}\ {\isacharbraceleft}{\kern0pt}{\isacharbraceright}{\kern0pt}\ \isavar{ar}\ \isavar{lv}\ \isavar{ante}\ \isaconst{sri{\isacharunderscore}{\kern0pt}noX}\ {\isacharparenleft}{\kern0pt}{\isasymlambda}{\isacharunderscore}{\kern0pt}\ {\isacharunderscore}{\kern0pt}{\isachardot}{\kern0pt}\ {\isacharbrackleft}{\kern0pt}{\isacharbrackright}{\kern0pt}{\isacharparenright}{\kern0pt}\ {\isacharparenleft}{\kern0pt}\isaconst{sri{\isacharunderscore}{\kern0pt}host{\isachardot}{\kern0pt}sri{\isacharunderscore}{\kern0pt}L}\ \isaconst{sri{\isacharunderscore}{\kern0pt}nlt}\ {\isacharbraceleft}{\kern0pt}{\isacharbraceright}{\kern0pt}\ \isavar{ar}\ \isavar{lv}\ \isavar{ante}\ \isaconst{sri{\isacharunderscore}{\kern0pt}noX}\ {\isacharparenleft}{\kern0pt}{\isasymlambda}{\isacharunderscore}{\kern0pt}\ {\isacharunderscore}{\kern0pt}{\isachardot}{\kern0pt}\ {\isacharbrackleft}{\kern0pt}{\isacharbrackright}{\kern0pt}{\isacharparenright}{\kern0pt}{\isacharparenright}{\kern0pt}\ {\isacharparenleft}{\kern0pt}{\isasymlambda}{\isacharunderscore}{\kern0pt}{\isachardot}{\kern0pt}\ \isaconst{True}{\isacharparenright}{\kern0pt}\ {\isacharequal}{\kern0pt}\ \isaconst{wosr}}%
}%
\SNIP{Hybrids-Paper-Statements:thm:sri-sound-noX-0}{%
\isakeywordONE{thm}\isamarkupfalse%
\ sri{\isacharunderscore}{\kern0pt}sound{\isacharunderscore}{\kern0pt}noX%
\isanewline%
}%
\SNIP{Hybrids-Paper-Statements:thm:sri-sound-noX-1}{%
\isa{{\isasymlbrakk}\isaconst{sri{\isacharunderscore}{\kern0pt}tab}\ \isavar{slt}\ \isavar{sR}\ \isavar{E}\ \isavar{ar}\ \isavar{lv}\ \isavar{ante}{\isacharsemicolon}{\kern0pt}\ \isaconst{sri{\isacharunderscore}{\kern0pt}ordv}\ \isavar{slt}\ \isavar{sR}{\isasymrbrakk}\ {\isasymLongrightarrow}\ \isaconst{sri{\isacharunderscore}{\kern0pt}sound}\ \isavar{slt}\ \isavar{sR}\ \isavar{E}\ \isavar{ar}\ \isavar{lv}\ \isavar{ante}\ \isaconst{sri{\isacharunderscore}{\kern0pt}noX}}%
}%
\SNIP{Hybrids-Paper-Statements:thm:sri-bad-bot-0}{%
\isakeywordONE{thm}\isamarkupfalse%
\ sri{\isacharunderscore}{\kern0pt}bad{\isacharunderscore}{\kern0pt}bot%
\isanewline%
}%
\SNIP{Hybrids-Paper-Statements:thm:sri-bad-bot-1}{%
\isa{\isaconst{prf{\isacharunderscore}{\kern0pt}derives{\isachardot}{\kern0pt}entails}\ {\isacharparenleft}{\kern0pt}\isaconst{sri{\isacharunderscore}{\kern0pt}host{\isachardot}{\kern0pt}sri{\isacharunderscore}{\kern0pt}derives}\ {\isacharbraceleft}{\kern0pt}{\isadigit{1}}{\isadigit{0}}{\isacharbraceright}{\kern0pt}\ {\isacharparenleft}{\kern0pt}{\isasymlambda}{\isacharunderscore}{\kern0pt}{\isachardot}{\kern0pt}\ {\isadigit{1}}{\isacharparenright}{\kern0pt}\ \isaconst{sri{\isacharunderscore}{\kern0pt}bad{\isacharunderscore}{\kern0pt}ante}\ \isaconst{sri{\isacharunderscore}{\kern0pt}noX}\ {\isacharparenleft}{\kern0pt}{\isasymlambda}{\isacharunderscore}{\kern0pt}\ {\isacharunderscore}{\kern0pt}{\isachardot}{\kern0pt}\ {\isacharbrackleft}{\kern0pt}{\isacharbrackright}{\kern0pt}{\isacharparenright}{\kern0pt}{\isacharparenright}{\kern0pt}\ {\isacharbraceleft}{\kern0pt}{\isacharbar}{\kern0pt}{\isacharbar}{\kern0pt}{\isacharbraceright}{\kern0pt}\ {\isacharparenleft}{\kern0pt}\isactrlbold {\isadigit{0}}\ \isactrlbold {\isacharequal}{\kern0pt}\ \isactrlbold n{\isadigit{1}}{\isacharparenright}{\kern0pt}}%
}%
\SNIP{Hybrids-Paper-Statements:thm:sri-bad-not-tab-0}{%
\isakeywordONE{thm}\isamarkupfalse%
\ sri{\isacharunderscore}{\kern0pt}bad{\isacharunderscore}{\kern0pt}not{\isacharunderscore}{\kern0pt}tab%
\isanewline%
}%
\SNIP{Hybrids-Paper-Statements:thm:sri-bad-not-tab-1}{%
\isa{{\isasymnot}\ \isaconst{sri{\isacharunderscore}{\kern0pt}tab}\ \isavar{slt}\ \isavar{sR}\ {\isacharbraceleft}{\kern0pt}{\isadigit{1}}{\isadigit{0}}{\isacharbraceright}{\kern0pt}\ {\isacharparenleft}{\kern0pt}{\isasymlambda}{\isacharunderscore}{\kern0pt}{\isachardot}{\kern0pt}\ {\isadigit{1}}{\isacharparenright}{\kern0pt}\ \isavar{lv}\ \isaconst{sri{\isacharunderscore}{\kern0pt}bad{\isacharunderscore}{\kern0pt}ante}}%
}%
\SNIP{Hybrids-Paper-Statements:thm:grk-tab-0}{%
\isakeywordONE{thm}\isamarkupfalse%
\ grk{\isacharunderscore}{\kern0pt}tab%
\isanewline%
}%
\SNIP{Hybrids-Paper-Statements:thm:grk-tab-1}{%
\isa{\isaconst{sri{\isacharunderscore}{\kern0pt}ord}\ \isavar{sR}\ {\isasymLongrightarrow}\ \isaconst{sri{\isacharunderscore}{\kern0pt}tab}\ \isavar{slt}\ \isavar{sR}\ \isaconst{grk{\isacharunderscore}{\kern0pt}E}\ \isaconst{grk{\isacharunderscore}{\kern0pt}ar}\ \isaconst{grk{\isacharunderscore}{\kern0pt}lv}\ \isaconst{grk{\isacharunderscore}{\kern0pt}ante}}%
}%
\SNIP{Hybrids-Paper-Statements:thm:grk-sound-0}{%
\isakeywordONE{thm}\isamarkupfalse%
\ grk{\isacharunderscore}{\kern0pt}sound%
\isanewline%
}%
\SNIP{Hybrids-Paper-Statements:thm:grk-sound-1}{%
\isa{\isaconst{sri{\isacharunderscore}{\kern0pt}sound}\ \isaconst{sri{\isacharunderscore}{\kern0pt}nlt}\ \isaconst{sri{\isacharunderscore}{\kern0pt}nR}\ \isaconst{grk{\isacharunderscore}{\kern0pt}E}\ \isaconst{grk{\isacharunderscore}{\kern0pt}ar}\ \isaconst{grk{\isacharunderscore}{\kern0pt}lv}\ \isaconst{grk{\isacharunderscore}{\kern0pt}ante}\ \isaconst{sri{\isacharunderscore}{\kern0pt}noX}}%
}%
\SNIP{Hybrids-Paper-Statements:thm:grk-consistent-0}{%
\isakeywordONE{thm}\isamarkupfalse%
\ grk{\isacharunderscore}{\kern0pt}consistent%
\isanewline%
}%
\SNIP{Hybrids-Paper-Statements:thm:grk-consistent-1}{%
\isa{{\isasymnot}\ \isaconst{grk{\isacharunderscore}{\kern0pt}ent}\ {\isacharbraceleft}{\kern0pt}{\isacharbar}{\kern0pt}{\isacharbar}{\kern0pt}{\isacharbraceright}{\kern0pt}\ {\isacharparenleft}{\kern0pt}\isactrlbold {\isadigit{0}}\ \isactrlbold {\isacharequal}{\kern0pt}\ \isactrlbold n{\isadigit{1}}{\isacharparenright}{\kern0pt}}%
}%
\SNIP{Hybrids-Paper-Statements:thm:grk-rim-host-top-0}{%
\isakeywordONE{thm}\isamarkupfalse%
\ grk{\isacharunderscore}{\kern0pt}rim{\isacharunderscore}{\kern0pt}host{\isacharunderscore}{\kern0pt}top%
\isanewline%
}%
\SNIP{Hybrids-Paper-Statements:thm:grk-rim-host-top-1}{%
\isa{\isaconst{rim{\isacharunderscore}{\kern0pt}host{\isacharunderscore}{\kern0pt}top}\ {\isacharparenleft}{\kern0pt}\isaconst{wftx}\ \isaconst{grk{\isacharunderscore}{\kern0pt}E}{\isacharparenright}{\kern0pt}\ {\isacharparenleft}{\kern0pt}\isaconst{hstepx}\ \isaconst{grk{\isacharunderscore}{\kern0pt}E}{\isacharparenright}{\kern0pt}\ \isaconst{grk{\isacharunderscore}{\kern0pt}ent}\ \isaconst{grk{\isacharunderscore}{\kern0pt}imp}}%
}%
\SNIP{Hybrids-Paper-Statements:thm:grk-soundT-0}{%
\isakeywordONE{thm}\isamarkupfalse%
\ grk{\isacharunderscore}{\kern0pt}soundT%
\isanewline%
}%
\SNIP{Hybrids-Paper-Statements:thm:grk-soundT-1}{%
\isa{{\isasymlbrakk}\isaconst{gml{\isacharunderscore}{\kern0pt}der}\ \isavar{J}{\isacharsemicolon}{\kern0pt}\ \isaconst{gms{\isacharunderscore}{\kern0pt}gml{\isacharunderscore}{\kern0pt}vctx}\ {\isacharparenleft}{\kern0pt}\isaconst{gms{\isacharunderscore}{\kern0pt}gml{\isacharunderscore}{\kern0pt}ctx}\ \isavar{J}{\isacharparenright}{\kern0pt}{\isasymrbrakk}\ {\isasymLongrightarrow}\ \isaconst{rim{\isacharunderscore}{\kern0pt}host{\isachardot}{\kern0pt}rim{\isacharunderscore}{\kern0pt}holds}\ \isaconst{grk{\isacharunderscore}{\kern0pt}ent}\ {\isacharparenleft}{\kern0pt}{\isasymlambda}{\isacharunderscore}{\kern0pt}{\isachardot}{\kern0pt}\ \isaconst{True}{\isacharparenright}{\kern0pt}\ \isaconst{grk{\isacharunderscore}{\kern0pt}imp}\ \isavar{J}}%
}%
\SNIP{Hybrids-Paper-Statements:thm:grk-soundT-El-0}{%
\isakeywordONE{thm}\isamarkupfalse%
\ grk{\isacharunderscore}{\kern0pt}soundT{\isacharunderscore}{\kern0pt}El%
\isanewline%
}%
\SNIP{Hybrids-Paper-Statements:thm:grk-soundT-El-1}{%
\isa{{\isasymlbrakk}\isaconst{gml{\isacharunderscore}{\kern0pt}der}\ {\isacharparenleft}{\kern0pt}\isaconst{JEl}\ \isavar{{\isasymGamma}}\ \isavar{a}\ \isavar{A}{\isacharparenright}{\kern0pt}{\isacharsemicolon}{\kern0pt}\ \isaconst{gms{\isacharunderscore}{\kern0pt}gml{\isacharunderscore}{\kern0pt}vctx}\ \isavar{{\isasymGamma}}{\isacharsemicolon}{\kern0pt}\ \isaconst{rim{\isacharunderscore}{\kern0pt}host{\isachardot}{\kern0pt}rim{\isacharunderscore}{\kern0pt}Rel}\ \isaconst{grk{\isacharunderscore}{\kern0pt}ent}\ \isaconst{grk{\isacharunderscore}{\kern0pt}imp}\ \isavar{{\isasymTheta}}\ {\isacharparenleft}{\kern0pt}\isaconst{map}\ \isaconst{gms{\isacharunderscore}{\kern0pt}erT}\ \isavar{{\isasymGamma}}{\isacharparenright}{\kern0pt}\ \isavar{{\isasymtau}}\ \isavar{{\isasymrho}}\ \isavar{{\isasymtau}{\isacharprime}{\kern0pt}}\ \isavar{{\isasymrho}{\isacharprime}{\kern0pt}}{\isasymrbrakk}\ {\isasymLongrightarrow}\ \isaconst{grk{\isacharunderscore}{\kern0pt}ent}\ \isavar{{\isasymTheta}}\ {\isacharparenleft}{\kern0pt}\isaconst{rim{\isacharunderscore}{\kern0pt}per}\ \isaconst{grk{\isacharunderscore}{\kern0pt}imp}\ {\isacharparenleft}{\kern0pt}\isaconst{gms{\isacharunderscore}{\kern0pt}erT}\ \isavar{A}{\isacharparenright}{\kern0pt}\ \isavar{{\isasymtau}}\ \isavar{{\isasymrho}}\ {\isacharparenleft}{\kern0pt}\isaconst{gmkC}\ {\isacharparenleft}{\kern0pt}\isaconst{gms{\isacharunderscore}{\kern0pt}subO}\ \isavar{{\isasymtau}}\ {\isacharparenleft}{\kern0pt}\isaconst{gms{\isacharunderscore}{\kern0pt}erO}\ \isavar{a}{\isacharparenright}{\kern0pt}{\isacharparenright}{\kern0pt}\ \isavar{{\isasymrho}}{\isacharparenright}{\kern0pt}\ {\isacharparenleft}{\kern0pt}\isaconst{gmkC}\ {\isacharparenleft}{\kern0pt}\isaconst{gms{\isacharunderscore}{\kern0pt}subO}\ \isavar{{\isasymtau}{\isacharprime}{\kern0pt}}\ {\isacharparenleft}{\kern0pt}\isaconst{gms{\isacharunderscore}{\kern0pt}erO}\ \isavar{a}{\isacharparenright}{\kern0pt}{\isacharparenright}{\kern0pt}\ \isavar{{\isasymrho}{\isacharprime}{\kern0pt}}{\isacharparenright}{\kern0pt}{\isacharparenright}{\kern0pt}}%
}%
\SNIP{Hybrids-Paper-Statements:thm:grk-total-N-0}{%
\isakeywordONE{thm}\isamarkupfalse%
\ grk{\isacharunderscore}{\kern0pt}total{\isacharunderscore}{\kern0pt}N%
\isanewline%
}%
\SNIP{Hybrids-Paper-Statements:thm:grk-total-N-1}{%
\isa{\isaconst{gml{\isacharunderscore}{\kern0pt}der}\ {\isacharparenleft}{\kern0pt}\isaconst{JEl}\ {\isacharbrackleft}{\kern0pt}{\isacharbrackright}{\kern0pt}\ \isavar{c}\ \isaconst{gmlNat}{\isacharparenright}{\kern0pt}\ {\isasymLongrightarrow}\ \isaconst{grk{\isacharunderscore}{\kern0pt}ent}\ {\isasymemptyset}\ {\isacharparenleft}{\kern0pt}\isaconst{dper}\ \isaconst{DN}\ {\isacharparenleft}{\kern0pt}\isaconst{gmkC}\ {\isacharparenleft}{\kern0pt}\isaconst{gms{\isacharunderscore}{\kern0pt}erO}\ \isavar{c}{\isacharparenright}{\kern0pt}\ {\isacharbrackleft}{\kern0pt}{\isacharbrackright}{\kern0pt}{\isacharparenright}{\kern0pt}\ {\isacharparenleft}{\kern0pt}\isaconst{gmkC}\ {\isacharparenleft}{\kern0pt}\isaconst{gms{\isacharunderscore}{\kern0pt}erO}\ \isavar{c}{\isacharparenright}{\kern0pt}\ {\isacharbrackleft}{\kern0pt}{\isacharbrackright}{\kern0pt}{\isacharparenright}{\kern0pt}{\isacharparenright}{\kern0pt}}%
}%
\SNIP{Hybrids-Paper-Statements:thm:grk-codeval-N-0}{%
\isakeywordONE{thm}\isamarkupfalse%
\ grk{\isacharunderscore}{\kern0pt}codeval{\isacharunderscore}{\kern0pt}N%
\isanewline%
}%
\SNIP{Hybrids-Paper-Statements:thm:grk-codeval-N-1}{%
\isa{\isaconst{gml{\isacharunderscore}{\kern0pt}der}\ {\isacharparenleft}{\kern0pt}\isaconst{JEl}\ {\isacharbrackleft}{\kern0pt}{\isacharbrackright}{\kern0pt}\ \isavar{c}\ \isaconst{gmlNat}{\isacharparenright}{\kern0pt}\ {\isasymLongrightarrow}\ {\isasymexists}{\isacharbang}{\kern0pt}\isabound{n}{\isachardot}{\kern0pt}\ \isaconst{grk{\isacharunderscore}{\kern0pt}ent}\ {\isasymemptyset}\ {\isacharparenleft}{\kern0pt}\isaconst{cmVal}\ {\isacharparenleft}{\kern0pt}\isaconst{gmkC}\ {\isacharparenleft}{\kern0pt}\isaconst{gms{\isacharunderscore}{\kern0pt}erO}\ \isavar{c}{\isacharparenright}{\kern0pt}\ {\isacharbrackleft}{\kern0pt}{\isacharbrackright}{\kern0pt}{\isacharparenright}{\kern0pt}\ {\isacharparenleft}{\kern0pt}\isactrlbold n\isabound{n}{\isacharparenright}{\kern0pt}{\isacharparenright}{\kern0pt}}%
}%
\SNIP{Hybrids-Paper-Statements:thm:grk-codeval-fun-0}{%
\isakeywordONE{thm}\isamarkupfalse%
\ grk{\isacharunderscore}{\kern0pt}codeval{\isacharunderscore}{\kern0pt}fun%
\isanewline%
}%
\SNIP{Hybrids-Paper-Statements:thm:grk-codeval-fun-1}{%
\isa{\isaconst{gml{\isacharunderscore}{\kern0pt}der}\ {\isacharparenleft}{\kern0pt}\isaconst{JEl}\ {\isacharbrackleft}{\kern0pt}{\isacharbrackright}{\kern0pt}\ \isavar{f}\ \isaconst{gpg{\isacharunderscore}{\kern0pt}ctl{\isacharunderscore}{\kern0pt}PiNN}{\isacharparenright}{\kern0pt}\ {\isasymLongrightarrow}\ {\isasymexists}{\isacharbang}{\kern0pt}\isabound{n}{\isachardot}{\kern0pt}\ \isaconst{grk{\isacharunderscore}{\kern0pt}ent}\ {\isasymemptyset}\ {\isacharparenleft}{\kern0pt}\isaconst{cmVal}\ {\isacharparenleft}{\kern0pt}\isaconst{cmApp}\ {\isacharparenleft}{\kern0pt}\isaconst{gmkC}\ {\isacharparenleft}{\kern0pt}\isaconst{gms{\isacharunderscore}{\kern0pt}erO}\ \isavar{f}{\isacharparenright}{\kern0pt}\ {\isacharbrackleft}{\kern0pt}{\isacharbrackright}{\kern0pt}{\isacharparenright}{\kern0pt}\ {\isacharparenleft}{\kern0pt}\isaconst{cmNum}\ {\isacharparenleft}{\kern0pt}\isactrlbold n\isavar{m}{\isacharparenright}{\kern0pt}{\isacharparenright}{\kern0pt}{\isacharparenright}{\kern0pt}\ {\isacharparenleft}{\kern0pt}\isactrlbold n\isabound{n}{\isacharparenright}{\kern0pt}{\isacharparenright}{\kern0pt}}%
}%
\SNIP{Hybrids-Paper-Statements:thm:grk-codeval-N-rga-0}{%
\isakeywordONE{thm}\isamarkupfalse%
\ grk{\isacharunderscore}{\kern0pt}codeval{\isacharunderscore}{\kern0pt}N{\isacharunderscore}{\kern0pt}rga%
\isanewline%
}%
\SNIP{Hybrids-Paper-Statements:thm:grk-codeval-N-rga-1}{%
\isa{\isaconst{gml{\isacharunderscore}{\kern0pt}der}\ {\isacharparenleft}{\kern0pt}\isaconst{JEl}\ {\isacharbrackleft}{\kern0pt}{\isacharbrackright}{\kern0pt}\ \isavar{c}\ \isaconst{gmlNat}{\isacharparenright}{\kern0pt}\ {\isasymLongrightarrow}\ {\isasymexists}{\isacharbang}{\kern0pt}\isabound{n}{\isachardot}{\kern0pt}\ {\isasymemptyset}\ {\isasymturnstile}\ \isaconst{cmVal}\ {\isacharparenleft}{\kern0pt}\isaconst{gmkC}\ {\isacharparenleft}{\kern0pt}\isaconst{gms{\isacharunderscore}{\kern0pt}erO}\ \isavar{c}{\isacharparenright}{\kern0pt}\ {\isacharbrackleft}{\kern0pt}{\isacharbrackright}{\kern0pt}{\isacharparenright}{\kern0pt}\ {\isacharparenleft}{\kern0pt}\isactrlbold n\isabound{n}{\isacharparenright}{\kern0pt}}%
}%
\SNIP{Hybrids-Paper-Statements:thm:grk-codeval-fun-rga-0}{%
\isakeywordONE{thm}\isamarkupfalse%
\ grk{\isacharunderscore}{\kern0pt}codeval{\isacharunderscore}{\kern0pt}fun{\isacharunderscore}{\kern0pt}rga%
\isanewline%
}%
\SNIP{Hybrids-Paper-Statements:thm:grk-codeval-fun-rga-1}{%
\isa{\isaconst{gml{\isacharunderscore}{\kern0pt}der}\ {\isacharparenleft}{\kern0pt}\isaconst{JEl}\ {\isacharbrackleft}{\kern0pt}{\isacharbrackright}{\kern0pt}\ \isavar{f}\ \isaconst{gpg{\isacharunderscore}{\kern0pt}ctl{\isacharunderscore}{\kern0pt}PiNN}{\isacharparenright}{\kern0pt}\ {\isasymLongrightarrow}\ {\isasymexists}{\isacharbang}{\kern0pt}\isabound{n}{\isachardot}{\kern0pt}\ {\isasymemptyset}\ {\isasymturnstile}\ \isaconst{cmVal}\ {\isacharparenleft}{\kern0pt}\isaconst{cmApp}\ {\isacharparenleft}{\kern0pt}\isaconst{gmkC}\ {\isacharparenleft}{\kern0pt}\isaconst{gms{\isacharunderscore}{\kern0pt}erO}\ \isavar{f}{\isacharparenright}{\kern0pt}\ {\isacharbrackleft}{\kern0pt}{\isacharbrackright}{\kern0pt}{\isacharparenright}{\kern0pt}\ {\isacharparenleft}{\kern0pt}\isaconst{cmNum}\ {\isacharparenleft}{\kern0pt}\isactrlbold n\isavar{m}{\isacharparenright}{\kern0pt}{\isacharparenright}{\kern0pt}{\isacharparenright}{\kern0pt}\ {\isacharparenleft}{\kern0pt}\isactrlbold n\isabound{n}{\isacharparenright}{\kern0pt}}%
}%
\SNIP{Hybrids-Paper-Statements:thm:grk-consistent-calc-0}{%
\isakeywordONE{thm}\isamarkupfalse%
\ grk{\isacharunderscore}{\kern0pt}consistent{\isacharunderscore}{\kern0pt}calc%
\isanewline%
}%
\SNIP{Hybrids-Paper-Statements:thm:grk-consistent-calc-1}{%
\isa{{\isasymnot}\ \isaconst{gml{\isacharunderscore}{\kern0pt}der}\ {\isacharparenleft}{\kern0pt}\isaconst{JEl}\ {\isacharbrackleft}{\kern0pt}{\isacharbrackright}{\kern0pt}\ \isavar{c}\ {\isacharparenleft}{\kern0pt}\isaconst{gmlFin}\ {\isadigit{0}}{\isacharparenright}{\kern0pt}{\isacharparenright}{\kern0pt}\isasep\isanewline%
}%
\SNIP{Hybrids-Paper-Statements:thm:grk-consistent-calc-2}{%
{\isasymnot}\ \isaconst{gml{\isacharunderscore}{\kern0pt}der}\ {\isacharparenleft}{\kern0pt}\isaconst{JElEq}\ {\isacharbrackleft}{\kern0pt}{\isacharbrackright}{\kern0pt}\ \isaconst{gmlZero}\ {\isacharparenleft}{\kern0pt}\isaconst{gmlSuc}\ \isaconst{gmlZero}{\isacharparenright}{\kern0pt}\ \isaconst{gmlNat}{\isacharparenright}{\kern0pt}}%
}%
\SNIP{Hybrids-Paper-Statements:thm:grk-curry-no-value-0}{%
\isakeywordONE{thm}\isamarkupfalse%
\ grk{\isacharunderscore}{\kern0pt}curry{\isacharunderscore}{\kern0pt}no{\isacharunderscore}{\kern0pt}value%
\isanewline%
}%
\SNIP{Hybrids-Paper-Statements:thm:grk-curry-no-value-1}{%
\isa{{\isasymnot}\ \isaconst{sri{\isacharunderscore}{\kern0pt}host{\isachardot}{\kern0pt}rko}\ \isaconst{grk{\isacharunderscore}{\kern0pt}E}\ \isaconst{grk{\isacharunderscore}{\kern0pt}ar}\ \isaconst{grk{\isacharunderscore}{\kern0pt}lv}\ \isaconst{grk{\isacharunderscore}{\kern0pt}ante}\ \isaconst{sri{\isacharunderscore}{\kern0pt}noX}\ {\isacharparenleft}{\kern0pt}{\isasymlambda}{\isacharunderscore}{\kern0pt}\ {\isacharunderscore}{\kern0pt}{\isachardot}{\kern0pt}\ {\isacharbrackleft}{\kern0pt}{\isacharbrackright}{\kern0pt}{\isacharparenright}{\kern0pt}\ {\isacharparenleft}{\kern0pt}\isaconst{sri{\isacharunderscore}{\kern0pt}host{\isachardot}{\kern0pt}sri{\isacharunderscore}{\kern0pt}L}\ \isaconst{sri{\isacharunderscore}{\kern0pt}nlt}\ \isaconst{grk{\isacharunderscore}{\kern0pt}E}\ \isaconst{grk{\isacharunderscore}{\kern0pt}ar}\ \isaconst{grk{\isacharunderscore}{\kern0pt}lv}\ \isaconst{grk{\isacharunderscore}{\kern0pt}ante}\ \isaconst{sri{\isacharunderscore}{\kern0pt}noX}\ {\isacharparenleft}{\kern0pt}{\isasymlambda}{\isacharunderscore}{\kern0pt}\ {\isacharunderscore}{\kern0pt}{\isachardot}{\kern0pt}\ {\isacharbrackleft}{\kern0pt}{\isacharbrackright}{\kern0pt}{\isacharparenright}{\kern0pt}{\isacharparenright}{\kern0pt}\ {\isacharparenleft}{\kern0pt}{\isasymlambda}{\isacharunderscore}{\kern0pt}{\isachardot}{\kern0pt}\ \isaconst{True}{\isacharparenright}{\kern0pt}\ \isavar{s}\ {\isacharparenleft}{\kern0pt}\isaconst{grk{\isacharunderscore}{\kern0pt}curry}\ \isavar{D}{\isacharparenright}{\kern0pt}\ \isavar{r}}%
}%
\SNIP{Hybrids-Paper-Statements:thm:grk-curry-not-N-0}{%
\isakeywordONE{thm}\isamarkupfalse%
\ grk{\isacharunderscore}{\kern0pt}curry{\isacharunderscore}{\kern0pt}not{\isacharunderscore}{\kern0pt}N%
\isanewline%
}%
\SNIP{Hybrids-Paper-Statements:thm:grk-curry-not-N-1}{%
\isa{{\isasymnot}\ \isaconst{grk{\isacharunderscore}{\kern0pt}ent}\ {\isasymemptyset}\ {\isacharparenleft}{\kern0pt}\isaconst{grk{\isacharunderscore}{\kern0pt}curry}\ \isavar{D}\ \isactrlbold N{\isacharparenright}{\kern0pt}}%
}%
\SNIP{Hybrids-Paper-Statements:thm:grk-curry-former-not-derivable-0}{%
\isakeywordONE{thm}\isamarkupfalse%
\ grk{\isacharunderscore}{\kern0pt}curry{\isacharunderscore}{\kern0pt}former{\isacharunderscore}{\kern0pt}not{\isacharunderscore}{\kern0pt}derivable%
\isanewline%
}%
\SNIP{Hybrids-Paper-Statements:thm:grk-curry-former-not-derivable-1}{%
\isa{{\isasymnot}\ \isaconst{grk{\isacharunderscore}{\kern0pt}ent}\ {\isasymemptyset}\ {\isacharparenleft}{\kern0pt}\isaconst{grk{\isacharunderscore}{\kern0pt}imp}\ \isavar{D}\ {\isacharparenleft}{\kern0pt}\isaconst{grk{\isacharunderscore}{\kern0pt}curry}\ \isavar{D}{\isacharparenright}{\kern0pt}\ {\isacharparenleft}{\kern0pt}\isaconst{grk{\isacharunderscore}{\kern0pt}curry}\ \isavar{D}{\isacharparenright}{\kern0pt}\ {\isacharparenleft}{\kern0pt}\isaconst{grk{\isacharunderscore}{\kern0pt}curry}\ \isavar{D}{\isacharparenright}{\kern0pt}\ {\isacharbrackleft}{\kern0pt}{\isacharbrackright}{\kern0pt}\ \isavar{b}{\isacharparenright}{\kern0pt}}%
}%
\SNIP{Hybrids-Paper-Statements:thm:grk-curryN-former-not-derivable-0}{%
\isakeywordONE{thm}\isamarkupfalse%
\ grk{\isacharunderscore}{\kern0pt}curryN{\isacharunderscore}{\kern0pt}former{\isacharunderscore}{\kern0pt}not{\isacharunderscore}{\kern0pt}derivable%
\isanewline%
}%
\SNIP{Hybrids-Paper-Statements:thm:grk-curryN-former-not-derivable-1}{%
\isa{{\isasymnot}\ \isaconst{grk{\isacharunderscore}{\kern0pt}ent}\ {\isasymemptyset}\ {\isacharparenleft}{\kern0pt}\isaconst{grk{\isacharunderscore}{\kern0pt}imp}\ \isavar{D}\ {\isacharparenleft}{\kern0pt}\isaconst{grk{\isacharunderscore}{\kern0pt}curryN}\ \isavar{D}\ \isavar{n}{\isacharparenright}{\kern0pt}\ {\isacharparenleft}{\kern0pt}\isaconst{grk{\isacharunderscore}{\kern0pt}curryN}\ \isavar{D}\ \isavar{n}{\isacharparenright}{\kern0pt}\ {\isacharparenleft}{\kern0pt}\isaconst{grk{\isacharunderscore}{\kern0pt}curryN}\ \isavar{D}\ \isavar{n}{\isacharparenright}{\kern0pt}\ {\isacharparenleft}{\kern0pt}\isaconst{replicate}\ \isavar{n}\ {\isacharparenleft}{\kern0pt}\isaconst{grk{\isacharunderscore}{\kern0pt}curryN}\ \isavar{D}\ \isavar{n}{\isacharparenright}{\kern0pt}{\isacharparenright}{\kern0pt}\ \isavar{b}{\isacharparenright}{\kern0pt}}%
}%
\SNIP{Hybrids-Paper-Statements:thm:grk-curry-hyp-bot-0}{%
\isakeywordONE{thm}\isamarkupfalse%
\ grk{\isacharunderscore}{\kern0pt}curry{\isacharunderscore}{\kern0pt}hyp{\isacharunderscore}{\kern0pt}bot%
\isanewline%
}%
\SNIP{Hybrids-Paper-Statements:thm:grk-curry-hyp-bot-1}{%
\isa{\isaconst{grk{\isacharunderscore}{\kern0pt}ent}\ {\isacharparenleft}{\kern0pt}\isaconst{grk{\isacharunderscore}{\kern0pt}curry}\ {\isacharparenleft}{\kern0pt}\isaconst{gmsPi}\ {\isacharparenleft}{\kern0pt}\isaconst{gmsFin}\ {\isadigit{0}}{\isacharparenright}{\kern0pt}\ {\isacharparenleft}{\kern0pt}\isaconst{gmsFin}\ {\isadigit{0}}{\isacharparenright}{\kern0pt}{\isacharparenright}{\kern0pt}\ {\isasymtriangleright}\ \isavar{{\isasymGamma}}{\isacharparenright}{\kern0pt}\ {\isacharparenleft}{\kern0pt}\isactrlbold {\isadigit{0}}\ \isactrlbold {\isacharequal}{\kern0pt}\ \isactrlbold n{\isadigit{1}}{\isacharparenright}{\kern0pt}}%
}%
\SNIP{Hybrids-Paper-Statements:thm:grk-ex-app-zero-0}{%
\isakeywordONE{thm}\isamarkupfalse%
\ grk{\isacharunderscore}{\kern0pt}ex{\isacharunderscore}{\kern0pt}app{\isacharunderscore}{\kern0pt}zero%
\isanewline%
}%
\SNIP{Hybrids-Paper-Statements:thm:grk-ex-app-zero-1}{%
\isa{\isaconst{grk{\isacharunderscore}{\kern0pt}ent}\ {\isasymemptyset}\ {\isacharparenleft}{\kern0pt}\isaconst{cmVal}\ {\isacharparenleft}{\kern0pt}\isaconst{gmkC}\ {\isacharparenleft}{\kern0pt}\isaconst{gms{\isacharunderscore}{\kern0pt}erO}\ {\isacharparenleft}{\kern0pt}\isaconst{gmlApp}\ \isaconst{grk{\isacharunderscore}{\kern0pt}ex{\isacharunderscore}{\kern0pt}A{\isadigit{0}}}\ \isaconst{grk{\isacharunderscore}{\kern0pt}ex{\isacharunderscore}{\kern0pt}id}{\isacharparenright}{\kern0pt}{\isacharparenright}{\kern0pt}\ {\isacharbrackleft}{\kern0pt}{\isacharbrackright}{\kern0pt}{\isacharparenright}{\kern0pt}\ {\isacharparenleft}{\kern0pt}\isactrlbold n\isavar{n}{\isacharparenright}{\kern0pt}{\isacharparenright}{\kern0pt}\ {\isacharequal}{\kern0pt}\ {\isacharparenleft}{\kern0pt}\isavar{n}\ {\isacharequal}{\kern0pt}\ {\isadigit{0}}{\isacharparenright}{\kern0pt}}%
}%
\SNIP{Hybrids-Paper-Statements:thm:ofam-def-0}{%
\isakeywordONE{thm}\isamarkupfalse%
\ ofam{\isacharunderscore}{\kern0pt}def%
\isanewline%
}%
\SNIP{Hybrids-Paper-Statements:thm:ofam-def-1}{%
\isa{\isaconst{ofam}\ \isavar{x}\ {\isasymequiv}\ \isactrlbold {\isasymlambda}\isaconst{cmp}\ \isaconst{sfiApp}\ \isactrlbold {\isasymcdot}\ {\isacharparenleft}{\kern0pt}\isactrlbold n{\isasymlangle}\isavar{x}{\isacharcomma}{\kern0pt}\isavar{x}{\isasymrangle}{\isacharparenright}{\kern0pt}\ \isactrlbold {\isasymcdot}\ \isactrlbold v\isactrlsub {\isadigit{0}}\ \isactrlbold {\isacharequal}{\kern0pt}\ \isactrlbold {\isadigit{0}}}%
}%
\SNIP{Hybrids-Paper-Statements:thm:ouniv-def-0}{%
\isakeywordONE{thm}\isamarkupfalse%
\ ouniv{\isacharunderscore}{\kern0pt}def%
\isanewline%
}%
\SNIP{Hybrids-Paper-Statements:thm:ouniv-def-1}{%
\isa{\isaconst{ouniv}\ \isavar{x}\ {\isasymequiv}\ \isactrlbold A\ \isactrlbold {\isasymcdot}\ \isaconst{ofam}\ \isavar{x}}%
}%
\SNIP{Hybrids-Paper-Statements:thm:rku-tab-0}{%
\isakeywordONE{thm}\isamarkupfalse%
\ rku{\isacharunderscore}{\kern0pt}tab%
\isanewline%
}%
\SNIP{Hybrids-Paper-Statements:thm:rku-tab-1}{%
\isa{\isaconst{sri{\isacharunderscore}{\kern0pt}ord}\ \isavar{sR}\ {\isasymLongrightarrow}\ \isaconst{sri{\isacharunderscore}{\kern0pt}tab}\ \isavar{slt}\ \isavar{sR}\ \isaconst{rku{\isacharunderscore}{\kern0pt}E}\ \isaconst{rku{\isacharunderscore}{\kern0pt}ar}\ \isaconst{rku{\isacharunderscore}{\kern0pt}lv}\ \isaconst{rku{\isacharunderscore}{\kern0pt}ante}}%
}%
\SNIP{Hybrids-Paper-Statements:thm:rku-tab-re-0}{%
\isakeywordONE{thm}\isamarkupfalse%
\ rku{\isacharunderscore}{\kern0pt}tab{\isacharunderscore}{\kern0pt}re%
\isanewline%
}%
\SNIP{Hybrids-Paper-Statements:thm:rku-tab-re-1}{%
\isa{\isaconst{sri{\isacharunderscore}{\kern0pt}ord}\ \isavar{sR}\ {\isasymLongrightarrow}\ \isaconst{sri{\isacharunderscore}{\kern0pt}tab{\isacharunderscore}{\kern0pt}re}\ \isavar{slt}\ \isavar{sR}\ \isaconst{rku{\isacharunderscore}{\kern0pt}E}\ \isaconst{rku{\isacharunderscore}{\kern0pt}ar}\ \isaconst{rku{\isacharunderscore}{\kern0pt}lv}\ \isaconst{rku{\isacharunderscore}{\kern0pt}ante}\ {\isacharparenleft}{\kern0pt}{\isasymlambda}\isabound{x}\ \isabound{y}{\isachardot}{\kern0pt}\ \isaconst{rku{\isacharunderscore}{\kern0pt}ar}\ \isabound{x}{\isacharparenright}{\kern0pt}\ {\isacharparenleft}{\kern0pt}{\isasymlambda}\isabound{x}\ \isabound{y}{\isachardot}{\kern0pt}\ {\isasymlbrace}\isaconst{rku{\isacharunderscore}{\kern0pt}ante}\ \isabound{x}\ {\isacharparenleft}{\kern0pt}\isaconst{decode}\ \isabound{y}{\isacharparenright}{\kern0pt}{\isasymrbrace}{\isacharparenright}{\kern0pt}}%
}%
\SNIP{Hybrids-Paper-Statements:thm:sri-halting-undecided-uniform-0}{%
\isakeywordONE{thm}\isamarkupfalse%
\ sri{\isacharunderscore}{\kern0pt}halting{\isacharunderscore}{\kern0pt}undecided{\isacharunderscore}{\kern0pt}uniform%
\isanewline%
}%
\SNIP{Hybrids-Paper-Statements:thm:sri-halting-undecided-uniform-1}{%
\isa{{\isasymexists}\isabound{x}{\isachardot}{\kern0pt}\ \isabound{x}\ {\isasymin}\ {\isacharminus}{\kern0pt}\ \isaconst{diagK}\ {\isasymand}\ {\isacharparenleft}{\kern0pt}{\isasymforall}\isabound{E}\ \isabound{ar}\ \isabound{lv}\ \isabound{ante}{\isachardot}{\kern0pt}\ \isaconst{sri{\isacharunderscore}{\kern0pt}tab{\isacharunderscore}{\kern0pt}lv}\ \isavar{slt}\ \isavar{sR}\ \isabound{E}\ \isabound{ar}\ \isabound{lv}\ \isabound{ante}\ {\isasymlongrightarrow}\ {\isasymnot}\ \isaconst{prf{\isacharunderscore}{\kern0pt}derives{\isachardot}{\kern0pt}entails}\ {\isacharparenleft}{\kern0pt}\isaconst{sri{\isacharunderscore}{\kern0pt}host{\isachardot}{\kern0pt}sri{\isacharunderscore}{\kern0pt}derives}\ \isabound{E}\ \isabound{ar}\ \isabound{ante}\ \isaconst{sri{\isacharunderscore}{\kern0pt}noX}\ {\isacharparenleft}{\kern0pt}{\isasymlambda}{\isacharunderscore}{\kern0pt}\ {\isacharunderscore}{\kern0pt}{\isachardot}{\kern0pt}\ {\isacharbrackleft}{\kern0pt}{\isacharbrackright}{\kern0pt}{\isacharparenright}{\kern0pt}{\isacharparenright}{\kern0pt}\ {\isasymemptyset}\ {\isacharparenleft}{\kern0pt}\isactrlbold A\ \isactrlbold {\isasymcdot}\ \isaconst{ofam}\ \isabound{x}{\isacharparenright}{\kern0pt}\ {\isasymand}\ {\isasymnot}\ \isaconst{prf{\isacharunderscore}{\kern0pt}derives{\isachardot}{\kern0pt}entails}\ {\isacharparenleft}{\kern0pt}\isaconst{sri{\isacharunderscore}{\kern0pt}host{\isachardot}{\kern0pt}sri{\isacharunderscore}{\kern0pt}derives}\ \isabound{E}\ \isabound{ar}\ \isabound{ante}\ \isaconst{sri{\isacharunderscore}{\kern0pt}noX}\ {\isacharparenleft}{\kern0pt}{\isasymlambda}{\isacharunderscore}{\kern0pt}\ {\isacharunderscore}{\kern0pt}{\isachardot}{\kern0pt}\ {\isacharbrackleft}{\kern0pt}{\isacharbrackright}{\kern0pt}{\isacharparenright}{\kern0pt}{\isacharparenright}{\kern0pt}\ {\isasymemptyset}\ {\isacharparenleft}{\kern0pt}\isactrlbold {\isasymnot}\isactrlbold A\ \isactrlbold {\isasymcdot}\ \isaconst{ofam}\ \isabound{x}{\isacharparenright}{\kern0pt}{\isacharparenright}{\kern0pt}}%
}%
\SNIP{Hybrids-Paper-Statements:thm:sri-no-ati-uniform-0}{%
\isakeywordONE{thm}\isamarkupfalse%
\ sri{\isacharunderscore}{\kern0pt}no{\isacharunderscore}{\kern0pt}ati{\isacharunderscore}{\kern0pt}uniform%
\isanewline%
}%
\SNIP{Hybrids-Paper-Statements:thm:sri-no-ati-uniform-1}{%
\isa{{\isasymexists}\isabound{x}{\isachardot}{\kern0pt}\ \isabound{x}\ {\isasymin}\ {\isacharminus}{\kern0pt}\ \isaconst{diagK}\ {\isasymand}\ {\isacharparenleft}{\kern0pt}{\isasymforall}\isabound{E}\ \isabound{ar}\ \isabound{lv}\ \isabound{ante}{\isachardot}{\kern0pt}\ \isaconst{sri{\isacharunderscore}{\kern0pt}tab{\isacharunderscore}{\kern0pt}lv}\ \isavar{slt}\ \isavar{sR}\ \isabound{E}\ \isabound{ar}\ \isabound{lv}\ \isabound{ante}\ {\isasymlongrightarrow}\ {\isasymnot}\ \isaconst{prf{\isacharunderscore}{\kern0pt}derives{\isachardot}{\kern0pt}entails}\ {\isacharparenleft}{\kern0pt}\isaconst{sri{\isacharunderscore}{\kern0pt}host{\isachardot}{\kern0pt}sri{\isacharunderscore}{\kern0pt}derives}\ \isabound{E}\ \isabound{ar}\ \isabound{ante}\ \isaconst{sri{\isacharunderscore}{\kern0pt}noX}\ {\isacharparenleft}{\kern0pt}{\isasymlambda}{\isacharunderscore}{\kern0pt}\ {\isacharunderscore}{\kern0pt}{\isachardot}{\kern0pt}\ {\isacharbrackleft}{\kern0pt}{\isacharbrackright}{\kern0pt}{\isacharparenright}{\kern0pt}{\isacharparenright}{\kern0pt}\ {\isasymemptyset}\ {\isacharparenleft}{\kern0pt}\isactrlbold A\ \isactrlbold {\isasymcdot}\ \isaconst{ofam}\ \isabound{x}\ \isactrlbold B{\isacharparenright}{\kern0pt}{\isacharparenright}{\kern0pt}}%
}%
\SNIP{Hybrids-Paper-Statements:thm:sri-ati-not-admissible-0}{%
\isakeywordONE{thm}\isamarkupfalse%
\ sri{\isacharunderscore}{\kern0pt}ati{\isacharunderscore}{\kern0pt}not{\isacharunderscore}{\kern0pt}admissible%
\isanewline%
}%
\SNIP{Hybrids-Paper-Statements:thm:sri-ati-not-admissible-1}{%
\isa{\isaconst{sri{\isacharunderscore}{\kern0pt}tab{\isacharunderscore}{\kern0pt}lv}\ \isavar{slt}\ \isavar{sR}\ \isavar{E}\ \isavar{ar}\ \isavar{lv}\ \isavar{ante}\ {\isasymLongrightarrow}\ {\isasymnot}\ {\isacharparenleft}{\kern0pt}{\isasymforall}\isabound{{\isasymGamma}}\ \isabound{u}{\isachardot}{\kern0pt}\ \isaconst{prf{\isacharunderscore}{\kern0pt}derives{\isachardot}{\kern0pt}entails}\ {\isacharparenleft}{\kern0pt}\isaconst{sri{\isacharunderscore}{\kern0pt}host{\isachardot}{\kern0pt}sri{\isacharunderscore}{\kern0pt}derives}\ \isavar{E}\ \isavar{ar}\ \isavar{ante}\ \isaconst{sri{\isacharunderscore}{\kern0pt}noX}\ {\isacharparenleft}{\kern0pt}{\isasymlambda}{\isacharunderscore}{\kern0pt}\ {\isacharunderscore}{\kern0pt}{\isachardot}{\kern0pt}\ {\isacharbrackleft}{\kern0pt}{\isacharbrackright}{\kern0pt}{\isacharparenright}{\kern0pt}{\isacharparenright}{\kern0pt}\ \isabound{{\isasymGamma}}\ {\isacharparenleft}{\kern0pt}\isactrlbold A\ \isactrlbold {\isasymcdot}\ {\isacharparenleft}{\kern0pt}\isactrlbold {\isasymlambda}{\isacharparenleft}{\kern0pt}{\isacharparenleft}{\kern0pt}{\isasymupharpoonleft}\isabound{u}{\isacharparenright}{\kern0pt}\ \isactrlbold {\isasymcdot}\ \isactrlbold v\isactrlsub {\isadigit{0}}\ \isactrlbold B{\isacharparenright}{\kern0pt}{\isacharparenright}{\kern0pt}{\isacharparenright}{\kern0pt}\ {\isasymlongrightarrow}\ \isaconst{prf{\isacharunderscore}{\kern0pt}derives{\isachardot}{\kern0pt}entails}\ {\isacharparenleft}{\kern0pt}\isaconst{sri{\isacharunderscore}{\kern0pt}host{\isachardot}{\kern0pt}sri{\isacharunderscore}{\kern0pt}derives}\ \isavar{E}\ \isavar{ar}\ \isavar{ante}\ \isaconst{sri{\isacharunderscore}{\kern0pt}noX}\ {\isacharparenleft}{\kern0pt}{\isasymlambda}{\isacharunderscore}{\kern0pt}\ {\isacharunderscore}{\kern0pt}{\isachardot}{\kern0pt}\ {\isacharbrackleft}{\kern0pt}{\isacharbrackright}{\kern0pt}{\isacharparenright}{\kern0pt}{\isacharparenright}{\kern0pt}\ \isabound{{\isasymGamma}}\ {\isacharparenleft}{\kern0pt}\isactrlbold A\ \isactrlbold {\isasymcdot}\ \isabound{u}\ \isactrlbold B{\isacharparenright}{\kern0pt}{\isacharparenright}{\kern0pt}}%
}%
\SNIP{Hybrids-Paper-Statements:thm:grk-no-ati-0}{%
\isakeywordONE{thm}\isamarkupfalse%
\ grk{\isacharunderscore}{\kern0pt}no{\isacharunderscore}{\kern0pt}ati%
\isanewline%
}%
\SNIP{Hybrids-Paper-Statements:thm:grk-no-ati-1}{%
\isa{{\isasymexists}\isabound{x}{\isachardot}{\kern0pt}\ \isabound{x}\ {\isasymin}\ {\isacharminus}{\kern0pt}\ \isaconst{diagK}\ {\isasymand}\ {\isasymnot}\ \isaconst{grk{\isacharunderscore}{\kern0pt}ent}\ {\isacharbraceleft}{\kern0pt}{\isacharbar}{\kern0pt}{\isacharbar}{\kern0pt}{\isacharbraceright}{\kern0pt}\ {\isacharparenleft}{\kern0pt}\isactrlbold A\ \isactrlbold {\isasymcdot}\ \isaconst{ofam}\ \isabound{x}\ \isactrlbold B{\isacharparenright}{\kern0pt}}%
}%
\SNIP{Hybrids-Paper-Statements:thm:grk-ati-not-admissible-0}{%
\isakeywordONE{thm}\isamarkupfalse%
\ grk{\isacharunderscore}{\kern0pt}ati{\isacharunderscore}{\kern0pt}not{\isacharunderscore}{\kern0pt}admissible%
\isanewline%
}%
\SNIP{Hybrids-Paper-Statements:thm:grk-ati-not-admissible-1}{%
\isa{{\isasymnot}\ {\isacharparenleft}{\kern0pt}{\isasymforall}\isabound{{\isasymGamma}}\ \isabound{u}{\isachardot}{\kern0pt}\ \isaconst{grk{\isacharunderscore}{\kern0pt}ent}\ \isabound{{\isasymGamma}}\ {\isacharparenleft}{\kern0pt}\isactrlbold A\ \isactrlbold {\isasymcdot}\ {\isacharparenleft}{\kern0pt}\isactrlbold {\isasymlambda}{\isacharparenleft}{\kern0pt}{\isacharparenleft}{\kern0pt}{\isasymupharpoonleft}\isabound{u}{\isacharparenright}{\kern0pt}\ \isactrlbold {\isasymcdot}\ \isactrlbold v\isactrlsub {\isadigit{0}}\ \isactrlbold B{\isacharparenright}{\kern0pt}{\isacharparenright}{\kern0pt}{\isacharparenright}{\kern0pt}\ {\isasymlongrightarrow}\ \isaconst{grk{\isacharunderscore}{\kern0pt}ent}\ \isabound{{\isasymGamma}}\ {\isacharparenleft}{\kern0pt}\isactrlbold A\ \isactrlbold {\isasymcdot}\ \isabound{u}\ \isactrlbold B{\isacharparenright}{\kern0pt}{\isacharparenright}{\kern0pt}}%
}%
\SNIP{Hybrids-Paper-Statements:thm:grk-tab-re-0}{%
\isakeywordONE{thm}\isamarkupfalse%
\ grk{\isacharunderscore}{\kern0pt}tab{\isacharunderscore}{\kern0pt}re%
\isanewline%
}%
\SNIP{Hybrids-Paper-Statements:thm:grk-tab-re-1}{%
\isa{\isaconst{sri{\isacharunderscore}{\kern0pt}ord}\ \isavar{sR}\ {\isasymLongrightarrow}\ \isaconst{sri{\isacharunderscore}{\kern0pt}tab{\isacharunderscore}{\kern0pt}re}\ \isavar{slt}\ \isavar{sR}\ \isaconst{grk{\isacharunderscore}{\kern0pt}E}\ \isaconst{grk{\isacharunderscore}{\kern0pt}ar}\ \isaconst{grk{\isacharunderscore}{\kern0pt}lv}\ \isaconst{grk{\isacharunderscore}{\kern0pt}ante}\ \isaconst{grk{\isacharunderscore}{\kern0pt}arC}\ \isaconst{grk{\isacharunderscore}{\kern0pt}anteC}}%
}%
\SNIP{Hybrids-Paper-Statements:thm:n2pr-grk-der-0}{%
\isakeywordONE{thm}\isamarkupfalse%
\ n{\isadigit{2}}pr{\isacharunderscore}{\kern0pt}grk{\isacharunderscore}{\kern0pt}der%
\isanewline%
}%
\SNIP{Hybrids-Paper-Statements:thm:n2pr-grk-der-1}{%
\isa{\isaconst{n{\isadigit{2}}pr}\ {\isacharparenleft}{\kern0pt}{\isasymlambda}\isabound{x}\ \isabound{y}{\isachardot}{\kern0pt}\ {\isasymlbrace}\isaconst{try{\isacharunderscore}{\kern0pt}rule}\ \isaconst{grk{\isacharunderscore}{\kern0pt}der}\ \isabound{x}\ \isabound{y}{\isasymrbrace}{\isacharparenright}{\kern0pt}}%
}%
\SNIP{Hybrids-Paper-Statements:thm:grk-entails-re-0}{%
\isakeywordONE{thm}\isamarkupfalse%
\ grk{\isacharunderscore}{\kern0pt}entails{\isacharunderscore}{\kern0pt}re%
\isanewline%
}%
\SNIP{Hybrids-Paper-Statements:thm:grk-entails-re-1}{%
\isa{\isaconst{renp}\ {\isacharparenleft}{\kern0pt}{\isasymlambda}\isabound{z}{\isachardot}{\kern0pt}\ \isaconst{grk{\isacharunderscore}{\kern0pt}ent}\ {\isacharparenleft}{\kern0pt}\isaconst{decode}\ {\isacharparenleft}{\kern0pt}\isaconst{cpx}\ \isabound{z}{\isacharparenright}{\kern0pt}{\isacharparenright}{\kern0pt}\ {\isacharparenleft}{\kern0pt}\isaconst{decode}\ {\isacharparenleft}{\kern0pt}\isaconst{cpy}\ \isabound{z}{\isacharparenright}{\kern0pt}{\isacharparenright}{\kern0pt}{\isacharparenright}{\kern0pt}}%
}%
\SNIP{Hybrids-Paper-Statements:thm:grk-re-not-recs-0}{%
\isakeywordONE{thm}\isamarkupfalse%
\ grk{\isacharunderscore}{\kern0pt}re{\isacharunderscore}{\kern0pt}not{\isacharunderscore}{\kern0pt}recs%
\isanewline%
}%
\SNIP{Hybrids-Paper-Statements:thm:grk-re-not-recs-1}{%
\isa{\isaconst{renp}\ {\isacharparenleft}{\kern0pt}{\isasymlambda}\isabound{z}{\isachardot}{\kern0pt}\ \isaconst{grk{\isacharunderscore}{\kern0pt}ent}\ {\isacharparenleft}{\kern0pt}\isaconst{decode}\ {\isacharparenleft}{\kern0pt}\isaconst{cpx}\ \isabound{z}{\isacharparenright}{\kern0pt}{\isacharparenright}{\kern0pt}\ {\isacharparenleft}{\kern0pt}\isaconst{decode}\ {\isacharparenleft}{\kern0pt}\isaconst{cpy}\ \isabound{z}{\isacharparenright}{\kern0pt}{\isacharparenright}{\kern0pt}{\isacharparenright}{\kern0pt}\ {\isasymand}\ {\isasymnot}\ \isaconst{recs}\ {\isacharbraceleft}{\kern0pt}\isabound{k}{\isachardot}{\kern0pt}\ \isaconst{grk{\isacharunderscore}{\kern0pt}ent}\ {\isasymemptyset}\ {\isacharparenleft}{\kern0pt}\isaconst{decode}\ \isabound{k}{\isacharparenright}{\kern0pt}{\isacharbraceright}{\kern0pt}}%
}%
\SNIP{Hybrids-Paper-Statements:thm:sri-noX-not-recs-0}{%
\isakeywordONE{thm}\isamarkupfalse%
\ sri{\isacharunderscore}{\kern0pt}noX{\isacharunderscore}{\kern0pt}not{\isacharunderscore}{\kern0pt}recs%
\isanewline%
}%
\SNIP{Hybrids-Paper-Statements:thm:sri-noX-not-recs-1}{%
\isa{{\isasymlbrakk}\isaconst{sri{\isacharunderscore}{\kern0pt}tab}\ \isavar{slt}\ \isavar{sR}\ \isavar{E}\ \isavar{ar}\ \isavar{lv}\ \isavar{ante}{\isacharsemicolon}{\kern0pt}\ \isaconst{sri{\isacharunderscore}{\kern0pt}ordv}\ \isavar{slt}\ \isavar{sR}{\isasymrbrakk}\ {\isasymLongrightarrow}\ {\isasymnot}\ \isaconst{recs}\ {\isacharbraceleft}{\kern0pt}\isabound{k}{\isachardot}{\kern0pt}\ \isaconst{prf{\isacharunderscore}{\kern0pt}derives{\isachardot}{\kern0pt}entails}\ {\isacharparenleft}{\kern0pt}\isaconst{sri{\isacharunderscore}{\kern0pt}host{\isachardot}{\kern0pt}sri{\isacharunderscore}{\kern0pt}derives}\ \isavar{E}\ \isavar{ar}\ \isavar{ante}\ \isaconst{sri{\isacharunderscore}{\kern0pt}noX}\ {\isacharparenleft}{\kern0pt}{\isasymlambda}{\isacharunderscore}{\kern0pt}\ {\isacharunderscore}{\kern0pt}{\isachardot}{\kern0pt}\ {\isacharbrackleft}{\kern0pt}{\isacharbrackright}{\kern0pt}{\isacharparenright}{\kern0pt}{\isacharparenright}{\kern0pt}\ {\isasymemptyset}\ {\isacharparenleft}{\kern0pt}\isaconst{decode}\ \isabound{k}{\isacharparenright}{\kern0pt}{\isacharbraceright}{\kern0pt}}%
}%
\SNIP{Hybrids-Paper-Statements:thm:grk-not-recs-0}{%
\isakeywordONE{thm}\isamarkupfalse%
\ grk{\isacharunderscore}{\kern0pt}not{\isacharunderscore}{\kern0pt}recs%
\isanewline%
}%
\SNIP{Hybrids-Paper-Statements:thm:grk-not-recs-1}{%
\isa{{\isasymnot}\ \isaconst{recs}\ {\isacharbraceleft}{\kern0pt}\isabound{k}{\isachardot}{\kern0pt}\ \isaconst{grk{\isacharunderscore}{\kern0pt}ent}\ {\isasymemptyset}\ {\isacharparenleft}{\kern0pt}\isaconst{decode}\ \isabound{k}{\isacharparenright}{\kern0pt}{\isacharbraceright}{\kern0pt}}%
}%
\SNIP{Hybrids-Paper-Statements:thm:rku-soundT-0}{%
\isakeywordONE{thm}\isamarkupfalse%
\ rku{\isacharunderscore}{\kern0pt}soundT%
\isanewline%
}%
\SNIP{Hybrids-Paper-Statements:thm:rku-soundT-1}{%
\isa{{\isasymlbrakk}\isaconst{gml{\isacharunderscore}{\kern0pt}der}\ \isavar{J}{\isacharsemicolon}{\kern0pt}\ \isaconst{gms{\isacharunderscore}{\kern0pt}gml{\isacharunderscore}{\kern0pt}vctx}\ {\isacharparenleft}{\kern0pt}\isaconst{gms{\isacharunderscore}{\kern0pt}gml{\isacharunderscore}{\kern0pt}ctx}\ \isavar{J}{\isacharparenright}{\kern0pt}{\isasymrbrakk}\ {\isasymLongrightarrow}\ \isaconst{rim{\isacharunderscore}{\kern0pt}host{\isachardot}{\kern0pt}rim{\isacharunderscore}{\kern0pt}holds}\ {\isacharparenleft}{\kern0pt}\isaconst{prf{\isacharunderscore}{\kern0pt}derives{\isachardot}{\kern0pt}entails}\ {\isacharparenleft}{\kern0pt}\isaconst{sri{\isacharunderscore}{\kern0pt}host{\isachardot}{\kern0pt}sri{\isacharunderscore}{\kern0pt}derives}\ \isaconst{rku{\isacharunderscore}{\kern0pt}E}\ \isaconst{rku{\isacharunderscore}{\kern0pt}ar}\ \isaconst{rku{\isacharunderscore}{\kern0pt}ante}\ \isaconst{sri{\isacharunderscore}{\kern0pt}noX}\ {\isacharparenleft}{\kern0pt}{\isasymlambda}{\isacharunderscore}{\kern0pt}\ {\isacharunderscore}{\kern0pt}{\isachardot}{\kern0pt}\ {\isacharbrackleft}{\kern0pt}{\isacharbrackright}{\kern0pt}{\isacharparenright}{\kern0pt}{\isacharparenright}{\kern0pt}{\isacharparenright}{\kern0pt}\ {\isacharparenleft}{\kern0pt}{\isasymlambda}{\isacharunderscore}{\kern0pt}{\isachardot}{\kern0pt}\ \isaconst{True}{\isacharparenright}{\kern0pt}\ \isaconst{rku{\isacharunderscore}{\kern0pt}impU}\ \isavar{J}}%
}%
\SNIP{Hybrids-Paper-Statements:thm:grk-total-fun-all-0}{%
\isakeywordONE{thm}\isamarkupfalse%
\ grk{\isacharunderscore}{\kern0pt}total{\isacharunderscore}{\kern0pt}fun{\isacharunderscore}{\kern0pt}all%
\isanewline%
}%
\SNIP{Hybrids-Paper-Statements:thm:grk-total-fun-all-1}{%
\isa{\isaconst{gml{\isacharunderscore}{\kern0pt}der}\ {\isacharparenleft}{\kern0pt}\isaconst{JEl}\ {\isacharbrackleft}{\kern0pt}{\isacharbrackright}{\kern0pt}\ \isavar{f}\ \isaconst{gpg{\isacharunderscore}{\kern0pt}ctl{\isacharunderscore}{\kern0pt}PiNN}{\isacharparenright}{\kern0pt}\ {\isasymLongrightarrow}\ \isaconst{grk{\isacharunderscore}{\kern0pt}ent}\ {\isasymemptyset}\ {\isacharparenleft}{\kern0pt}\isactrlbold A\ \isactrlbold {\isasymcdot}\ {\isacharparenleft}{\kern0pt}\isactrlbold {\isasymlambda}\isaconst{dper}\ \isaconst{DN}\ {\isacharparenleft}{\kern0pt}\isaconst{cmApp}\ {\isacharparenleft}{\kern0pt}\isaconst{gmkC}\ {\isacharparenleft}{\kern0pt}\isaconst{gms{\isacharunderscore}{\kern0pt}erO}\ \isavar{f}{\isacharparenright}{\kern0pt}\ {\isacharbrackleft}{\kern0pt}{\isacharbrackright}{\kern0pt}{\isacharparenright}{\kern0pt}\ {\isacharparenleft}{\kern0pt}\isaconst{cmNum}\ \isactrlbold v\isactrlsub {\isadigit{0}}{\isacharparenright}{\kern0pt}{\isacharparenright}{\kern0pt}\ {\isacharparenleft}{\kern0pt}\isaconst{cmApp}\ {\isacharparenleft}{\kern0pt}\isaconst{gmkC}\ {\isacharparenleft}{\kern0pt}\isaconst{gms{\isacharunderscore}{\kern0pt}erO}\ \isavar{f}{\isacharparenright}{\kern0pt}\ {\isacharbrackleft}{\kern0pt}{\isacharbrackright}{\kern0pt}{\isacharparenright}{\kern0pt}\ {\isacharparenleft}{\kern0pt}\isaconst{cmNum}\ \isactrlbold v\isactrlsub {\isadigit{0}}{\isacharparenright}{\kern0pt}{\isacharparenright}{\kern0pt}{\isacharparenright}{\kern0pt}{\isacharparenright}{\kern0pt}}%
}%
\SNIP{Hybrids-Paper-Statements:thm:grk-total-fun-all-wft-0}{%
\isakeywordONE{thm}\isamarkupfalse%
\ grk{\isacharunderscore}{\kern0pt}total{\isacharunderscore}{\kern0pt}fun{\isacharunderscore}{\kern0pt}all{\isacharunderscore}{\kern0pt}wft%
\isanewline%
}%
\SNIP{Hybrids-Paper-Statements:thm:grk-total-fun-all-wft-1}{%
\isa{\isaconst{wft}\ {\isacharparenleft}{\kern0pt}\isactrlbold A\ \isactrlbold {\isasymcdot}\ {\isacharparenleft}{\kern0pt}\isactrlbold {\isasymlambda}\isaconst{dper}\ \isaconst{DN}\ {\isacharparenleft}{\kern0pt}\isaconst{cmApp}\ {\isacharparenleft}{\kern0pt}\isaconst{gmkC}\ \isavar{t}\ {\isacharbrackleft}{\kern0pt}{\isacharbrackright}{\kern0pt}{\isacharparenright}{\kern0pt}\ {\isacharparenleft}{\kern0pt}\isaconst{cmNum}\ \isactrlbold v\isactrlsub {\isadigit{0}}{\isacharparenright}{\kern0pt}{\isacharparenright}{\kern0pt}\ {\isacharparenleft}{\kern0pt}\isaconst{cmApp}\ {\isacharparenleft}{\kern0pt}\isaconst{gmkC}\ \isavar{t}\ {\isacharbrackleft}{\kern0pt}{\isacharbrackright}{\kern0pt}{\isacharparenright}{\kern0pt}\ {\isacharparenleft}{\kern0pt}\isaconst{cmNum}\ \isactrlbold v\isactrlsub {\isadigit{0}}{\isacharparenright}{\kern0pt}{\isacharparenright}{\kern0pt}{\isacharparenright}{\kern0pt}{\isacharparenright}{\kern0pt}}%
}%
\SNIP{Hybrids-Paper-Statements:thm:rsx-T-A-0}{%
\isakeywordONE{thm}\isamarkupfalse%
\ rsx{\isacharunderscore}{\kern0pt}T{\isacharunderscore}{\kern0pt}A%
\isanewline%
}%
\SNIP{Hybrids-Paper-Statements:thm:rsx-T-A-1}{%
\isa{\isavar{x}\ {\isasymin}\ \isaconst{rsxA}\ {\isasymLongrightarrow}\ {\isasymemptyset}\ {\isasymturnstile}\ \isaconst{rsxT}\ \isavar{x}}%
}%
\SNIP{Hybrids-Paper-Statements:thm:rsx-T-B-0}{%
\isakeywordONE{thm}\isamarkupfalse%
\ rsx{\isacharunderscore}{\kern0pt}T{\isacharunderscore}{\kern0pt}B%
\isanewline%
}%
\SNIP{Hybrids-Paper-Statements:thm:rsx-T-B-1}{%
\isa{\isavar{x}\ {\isasymin}\ \isaconst{rsxB}\ {\isasymLongrightarrow}\ {\isasymemptyset}\ {\isasymturnstile}\ \isactrlbold {\isasymnot}\isaconst{rsxT}\ \isavar{x}}%
}%
\SNIP{Hybrids-Paper-Statements:thm:rga-rosser-nonrec-0}{%
\isakeywordONE{thm}\isamarkupfalse%
\ rga{\isacharunderscore}{\kern0pt}rosser{\isacharunderscore}{\kern0pt}nonrec%
\isanewline%
}%
\SNIP{Hybrids-Paper-Statements:thm:rga-rosser-nonrec-1}{%
\isa{{\isasymlbrakk}{\isasymforall}\isabound{x}{\isasymin}\isaconst{rsxA}{\isachardot}{\kern0pt}\ {\isasymlbrace}\isaconst{rsxT}\ \isabound{x}{\isasymrbrace}\ {\isasymin}\ \isavar{S}{\isacharsemicolon}{\kern0pt}\ {\isasymforall}\isabound{x}{\isasymin}\isaconst{rsxB}{\isachardot}{\kern0pt}\ {\isasymlbrace}\isactrlbold {\isasymnot}\isaconst{rsxT}\ \isabound{x}{\isasymrbrace}\ {\isasymin}\ \isavar{S}{\isacharsemicolon}{\kern0pt}\ {\isasymforall}\isabound{c}{\isachardot}{\kern0pt}\ {\isasymnot}\ {\isacharparenleft}{\kern0pt}{\isasymlbrace}\isabound{c}{\isasymrbrace}\ {\isasymin}\ \isavar{S}\ {\isasymand}\ {\isasymlbrace}\isactrlbold {\isasymnot}\isabound{c}{\isasymrbrace}\ {\isasymin}\ \isavar{S}{\isacharparenright}{\kern0pt}{\isasymrbrakk}\ {\isasymLongrightarrow}\ {\isasymnot}\ \isaconst{recs}\ \isavar{S}}%
}%
\SNIP{Hybrids-Paper-Statements:thm:rga-rosser-nonrec-ent-0}{%
\isakeywordONE{thm}\isamarkupfalse%
\ rga{\isacharunderscore}{\kern0pt}rosser{\isacharunderscore}{\kern0pt}nonrec{\isacharunderscore}{\kern0pt}ent%
\isanewline%
}%
\SNIP{Hybrids-Paper-Statements:thm:rga-rosser-nonrec-ent-1}{%
\isa{{\isasymlbrakk}{\isasymAnd}\isabound{c}{\isachardot}{\kern0pt}\ {\isasymemptyset}\ {\isasymturnstile}\ \isabound{c}\ {\isasymLongrightarrow}\ \isavar{Ent}\ \isabound{c}{\isacharsemicolon}{\kern0pt}\ {\isasymAnd}\isabound{c}{\isachardot}{\kern0pt}\ {\isasymnot}\ {\isacharparenleft}{\kern0pt}\isavar{Ent}\ \isabound{c}\ {\isasymand}\ \isavar{Ent}\ {\isacharparenleft}{\kern0pt}\isactrlbold {\isasymnot}\isabound{c}{\isacharparenright}{\kern0pt}{\isacharparenright}{\kern0pt}{\isasymrbrakk}\ {\isasymLongrightarrow}\ {\isasymnot}\ \isaconst{recs}\ {\isacharbraceleft}{\kern0pt}{\isasymlbrace}\isabound{c}{\isasymrbrace}\ {\isacharbar}{\kern0pt}\isabound{c}{\isachardot}{\kern0pt}\ \isavar{Ent}\ \isabound{c}{\isacharbraceright}{\kern0pt}}%
}%
\SNIP{Hybrids-Paper-Statements:thm:rga-rosser-nonrec-ent-closed-0}{%
\isakeywordONE{thm}\isamarkupfalse%
\ rga{\isacharunderscore}{\kern0pt}rosser{\isacharunderscore}{\kern0pt}nonrec{\isacharunderscore}{\kern0pt}ent{\isacharunderscore}{\kern0pt}closed%
\isanewline%
}%
\SNIP{Hybrids-Paper-Statements:thm:rga-rosser-nonrec-ent-closed-1}{%
\isa{{\isasymlbrakk}{\isasymAnd}\isabound{c}{\isachardot}{\kern0pt}\ {\isasymlbrakk}\isaconst{Syntax{\isacharunderscore}{\kern0pt}Term{\isachardot}{\kern0pt}closed}\ \isabound{c}{\isacharsemicolon}{\kern0pt}\ \isaconst{wft}\ \isabound{c}{\isacharsemicolon}{\kern0pt}\ {\isasymemptyset}\ {\isasymturnstile}\ \isabound{c}{\isasymrbrakk}\ {\isasymLongrightarrow}\ \isavar{Ent}\ \isabound{c}{\isacharsemicolon}{\kern0pt}\ {\isasymAnd}\isabound{c}{\isachardot}{\kern0pt}\ {\isasymnot}\ {\isacharparenleft}{\kern0pt}\isavar{Ent}\ \isabound{c}\ {\isasymand}\ \isavar{Ent}\ {\isacharparenleft}{\kern0pt}\isactrlbold {\isasymnot}\isabound{c}{\isacharparenright}{\kern0pt}{\isacharparenright}{\kern0pt}{\isasymrbrakk}\ {\isasymLongrightarrow}\ {\isasymnot}\ \isaconst{recs}\ {\isacharbraceleft}{\kern0pt}{\isasymlbrace}\isabound{c}{\isasymrbrace}\ {\isacharbar}{\kern0pt}\isabound{c}{\isachardot}{\kern0pt}\ \isavar{Ent}\ \isabound{c}{\isacharbraceright}{\kern0pt}}%
}%
\SNIP{Hybrids-Paper-Statements:thm:rga-thm-nonrec-0}{%
\isakeywordONE{thm}\isamarkupfalse%
\ rga{\isacharunderscore}{\kern0pt}thm{\isacharunderscore}{\kern0pt}nonrec%
\isanewline%
}%
\SNIP{Hybrids-Paper-Statements:thm:rga-thm-nonrec-1}{%
\isa{{\isasymnot}\ \isaconst{recs}\ {\isacharbraceleft}{\kern0pt}{\isasymlbrace}\isabound{c}{\isasymrbrace}\ {\isacharbar}{\kern0pt}\isabound{c}{\isachardot}{\kern0pt}\ {\isasymemptyset}\ {\isasymturnstile}\ \isabound{c}{\isacharbraceright}{\kern0pt}}%
}%
\SNIP{Hybrids-Paper-Statements:thm:sri-noX-rosser-not-recs-0}{%
\isakeywordONE{thm}\isamarkupfalse%
\ sri{\isacharunderscore}{\kern0pt}noX{\isacharunderscore}{\kern0pt}rosser{\isacharunderscore}{\kern0pt}not{\isacharunderscore}{\kern0pt}recs%
\isanewline%
}%
\SNIP{Hybrids-Paper-Statements:thm:sri-noX-rosser-not-recs-1}{%
\isa{{\isasymlbrakk}\isaconst{sri{\isacharunderscore}{\kern0pt}tab}\ \isavar{slt}\ \isavar{sR}\ \isavar{E}\ \isavar{ar}\ \isavar{lv}\ \isavar{ante}{\isacharsemicolon}{\kern0pt}\ \isaconst{sri{\isacharunderscore}{\kern0pt}ordv}\ \isavar{slt}\ \isavar{sR}{\isasymrbrakk}\ {\isasymLongrightarrow}\ {\isasymnot}\ \isaconst{recs}\ {\isacharbraceleft}{\kern0pt}{\isasymlbrace}\isabound{c}{\isasymrbrace}\ {\isacharbar}{\kern0pt}\isabound{c}{\isachardot}{\kern0pt}\ \isaconst{prf{\isacharunderscore}{\kern0pt}derives{\isachardot}{\kern0pt}entails}\ {\isacharparenleft}{\kern0pt}\isaconst{sri{\isacharunderscore}{\kern0pt}host{\isachardot}{\kern0pt}sri{\isacharunderscore}{\kern0pt}derives}\ \isavar{E}\ \isavar{ar}\ \isavar{ante}\ \isaconst{sri{\isacharunderscore}{\kern0pt}noX}\ {\isacharparenleft}{\kern0pt}{\isasymlambda}{\isacharunderscore}{\kern0pt}\ {\isacharunderscore}{\kern0pt}{\isachardot}{\kern0pt}\ {\isacharbrackleft}{\kern0pt}{\isacharbrackright}{\kern0pt}{\isacharparenright}{\kern0pt}{\isacharparenright}{\kern0pt}\ {\isasymemptyset}\ \isabound{c}{\isacharbraceright}{\kern0pt}}%
}%
\SNIP{Hybrids-Paper-Statements:thm:rku-rosser-not-recs-0}{%
\isakeywordONE{thm}\isamarkupfalse%
\ rku{\isacharunderscore}{\kern0pt}rosser{\isacharunderscore}{\kern0pt}not{\isacharunderscore}{\kern0pt}recs%
\isanewline%
}%
\SNIP{Hybrids-Paper-Statements:thm:rku-rosser-not-recs-1}{%
\isa{{\isasymnot}\ \isaconst{recs}\ {\isacharbraceleft}{\kern0pt}{\isasymlbrace}\isabound{c}{\isasymrbrace}\ {\isacharbar}{\kern0pt}\isabound{c}{\isachardot}{\kern0pt}\ \isaconst{prf{\isacharunderscore}{\kern0pt}derives{\isachardot}{\kern0pt}entails}\ {\isacharparenleft}{\kern0pt}\isaconst{sri{\isacharunderscore}{\kern0pt}host{\isachardot}{\kern0pt}sri{\isacharunderscore}{\kern0pt}derives}\ \isaconst{rku{\isacharunderscore}{\kern0pt}E}\ \isaconst{rku{\isacharunderscore}{\kern0pt}ar}\ \isaconst{rku{\isacharunderscore}{\kern0pt}ante}\ \isaconst{sri{\isacharunderscore}{\kern0pt}noX}\ {\isacharparenleft}{\kern0pt}{\isasymlambda}{\isacharunderscore}{\kern0pt}\ {\isacharunderscore}{\kern0pt}{\isachardot}{\kern0pt}\ {\isacharbrackleft}{\kern0pt}{\isacharbrackright}{\kern0pt}{\isacharparenright}{\kern0pt}{\isacharparenright}{\kern0pt}\ {\isasymemptyset}\ \isabound{c}{\isacharbraceright}{\kern0pt}}%
}%
\SNIP{Hybrids-Paper-Statements:thm:grk-rosser-not-recs-0}{%
\isakeywordONE{thm}\isamarkupfalse%
\ grk{\isacharunderscore}{\kern0pt}rosser{\isacharunderscore}{\kern0pt}not{\isacharunderscore}{\kern0pt}recs%
\isanewline%
}%
\SNIP{Hybrids-Paper-Statements:thm:grk-rosser-not-recs-1}{%
\isa{{\isasymnot}\ \isaconst{recs}\ {\isacharbraceleft}{\kern0pt}{\isasymlbrace}\isabound{c}{\isasymrbrace}\ {\isacharbar}{\kern0pt}\isabound{c}{\isachardot}{\kern0pt}\ \isaconst{grk{\isacharunderscore}{\kern0pt}ent}\ {\isasymemptyset}\ \isabound{c}{\isacharbraceright}{\kern0pt}}%
}%
\SNIP{Hybrids-Paper-Statements:thm:sri-gd-0}{%
\isakeywordONE{thm}\isamarkupfalse%
\ sri{\isacharunderscore}{\kern0pt}gd{\isachardot}{\kern0pt}intros%
\isanewline%
}%
\SNIP{Hybrids-Paper-Statements:thm:sri-gd-1}{%
\isa{\isaconst{sri{\isacharunderscore}{\kern0pt}gd}\ \isavar{slt}\ \isavar{sR}\ \isavar{E}\ \isavar{rk}\ \isavar{ar}\ \isavar{r{\isadigit{0}}{\isachardot}{\kern0pt}{\isadigit{0}}}\ \isavar{{\isasymbeta}}\ \isavar{N}\ \isavar{M}\ {\isacharparenleft}{\kern0pt}\isaconst{trmVar}\ \isavar{x}{\isacharparenright}{\kern0pt}\isasep\isanewline%
}%
\SNIP{Hybrids-Paper-Statements:thm:sri-gd-2}{%
{\isasymlbrakk}\isavar{op}\ {\isasymin}\ \isavar{E}\ {\isasymlongrightarrow}\ \isavar{rk}\ \isavar{op}\ {\isacharless}{\kern0pt}\ \isavar{r{\isadigit{0}}{\isachardot}{\kern0pt}{\isadigit{0}}}{\isacharsemicolon}{\kern0pt}\ {\isasymforall}\isabound{t}{\isasymin}\isaconst{set}\ \isavar{ts}{\isachardot}{\kern0pt}\ \isaconst{sri{\isacharunderscore}{\kern0pt}gd}\ \isavar{slt}\ \isavar{sR}\ \isavar{E}\ \isavar{rk}\ \isavar{ar}\ \isavar{r{\isadigit{0}}{\isachardot}{\kern0pt}{\isadigit{0}}}\ \isavar{{\isasymbeta}}\ {\isacharparenleft}{\kern0pt}\isaconst{sri{\isacharunderscore}{\kern0pt}shs}\ \isavar{nb}\ \isavar{N}{\isacharparenright}{\kern0pt}\ {\isacharparenleft}{\kern0pt}\isaconst{sri{\isacharunderscore}{\kern0pt}shs}\ \isavar{nb}\ \isavar{M}{\isacharparenright}{\kern0pt}\ \isabound{t}{\isasymrbrakk}\ {\isasymLongrightarrow}\ \isaconst{sri{\isacharunderscore}{\kern0pt}gd}\ \isavar{slt}\ \isavar{sR}\ \isavar{E}\ \isavar{rk}\ \isavar{ar}\ \isavar{r{\isadigit{0}}{\isachardot}{\kern0pt}{\isadigit{0}}}\ \isavar{{\isasymbeta}}\ \isavar{N}\ \isavar{M}\ {\isacharparenleft}{\kern0pt}\isaconst{trmOpr}\ \isavar{op}\ \isavar{nb}\ \isavar{ts}{\isacharparenright}{\kern0pt}\isasep\isanewline%
}%
\SNIP{Hybrids-Paper-Statements:thm:sri-gd-3}{%
\isaconst{sri{\isacharunderscore}{\kern0pt}gd}\ \isavar{slt}\ \isavar{sR}\ \isavar{E}\ \isavar{rk}\ \isavar{ar}\ \isavar{r{\isadigit{0}}{\isachardot}{\kern0pt}{\isadigit{0}}}\ \isavar{{\isasymbeta}}\ {\isacharparenleft}{\kern0pt}\isaconst{insert}\ {\isadigit{0}}\ {\isacharparenleft}{\kern0pt}\isaconst{Suc}\ {\isacharbackquote}{\kern0pt}\ \isavar{N}{\isacharparenright}{\kern0pt}{\isacharparenright}{\kern0pt}\ {\isacharparenleft}{\kern0pt}\isaconst{Suc}\ {\isacharbackquote}{\kern0pt}\ \isavar{M}{\isacharparenright}{\kern0pt}\ \isavar{b}\ {\isasymLongrightarrow}\ \isaconst{sri{\isacharunderscore}{\kern0pt}gd}\ \isavar{slt}\ \isavar{sR}\ \isavar{E}\ \isavar{rk}\ \isavar{ar}\ \isavar{r{\isadigit{0}}{\isachardot}{\kern0pt}{\isadigit{0}}}\ \isavar{{\isasymbeta}}\ \isavar{N}\ \isavar{M}\ {\isacharparenleft}{\kern0pt}\isactrlbold A\ \isactrlbold {\isasymcdot}\ {\isacharparenleft}{\kern0pt}\isactrlbold {\isasymlambda}\isavar{b}{\isacharparenright}{\kern0pt}{\isacharparenright}{\kern0pt}\isasep\isanewline%
}%
\SNIP{Hybrids-Paper-Statements:thm:sri-gd-4}{%
\isaconst{sri{\isacharunderscore}{\kern0pt}gd}\ \isavar{slt}\ \isavar{sR}\ \isavar{E}\ \isavar{rk}\ \isavar{ar}\ \isavar{r{\isadigit{0}}{\isachardot}{\kern0pt}{\isadigit{0}}}\ \isavar{{\isasymbeta}}\ {\isacharparenleft}{\kern0pt}\isaconst{insert}\ {\isadigit{0}}\ {\isacharparenleft}{\kern0pt}\isaconst{Suc}\ {\isacharbackquote}{\kern0pt}\ \isavar{N}{\isacharparenright}{\kern0pt}{\isacharparenright}{\kern0pt}\ {\isacharparenleft}{\kern0pt}\isaconst{Suc}\ {\isacharbackquote}{\kern0pt}\ \isavar{M}{\isacharparenright}{\kern0pt}\ \isavar{b}\ {\isasymLongrightarrow}\ \isaconst{sri{\isacharunderscore}{\kern0pt}gd}\ \isavar{slt}\ \isavar{sR}\ \isavar{E}\ \isavar{rk}\ \isavar{ar}\ \isavar{r{\isadigit{0}}{\isachardot}{\kern0pt}{\isadigit{0}}}\ \isavar{{\isasymbeta}}\ \isavar{N}\ \isavar{M}\ {\isacharparenleft}{\kern0pt}{\isacharparenleft}{\kern0pt}\isactrlbold {\isasymlambda}\isavar{b}{\isacharparenright}{\kern0pt}\ \isactrlbold {\isasymcdot}\ {\isacharparenleft}{\kern0pt}\isactrlbold n\isavar{n}{\isacharparenright}{\kern0pt}{\isacharparenright}{\kern0pt}\isasep\isanewline%
}%
\SNIP{Hybrids-Paper-Statements:thm:sri-gd-5}{%
{\isasymlbrakk}\isavar{j}\ {\isasymin}\ \isavar{E}{\isacharsemicolon}{\kern0pt}\ \isavar{rk}\ \isavar{j}\ {\isacharequal}{\kern0pt}\ \isavar{r{\isadigit{0}}{\isachardot}{\kern0pt}{\isadigit{0}}}{\isacharsemicolon}{\kern0pt}\ {\isadigit{0}}\ {\isacharless}{\kern0pt}\ \isavar{ar}\ \isavar{j}{\isacharsemicolon}{\kern0pt}\ \isaconst{sri{\isacharunderscore}{\kern0pt}low}\ {\isacharparenleft}{\kern0pt}\isavar{slt}\ \isavar{r{\isadigit{0}}{\isachardot}{\kern0pt}{\isadigit{0}}}{\isacharparenright}{\kern0pt}\ \isavar{{\isasymbeta}}\ \isavar{M}\ \isavar{a}{\isasymrbrakk}\ {\isasymLongrightarrow}\ \isaconst{sri{\isacharunderscore}{\kern0pt}gd}\ \isavar{slt}\ \isavar{sR}\ \isavar{E}\ \isavar{rk}\ \isavar{ar}\ \isavar{r{\isadigit{0}}{\isachardot}{\kern0pt}{\isadigit{0}}}\ \isavar{{\isasymbeta}}\ \isavar{N}\ \isavar{M}\ {\isacharparenleft}{\kern0pt}\isaconst{trmOpr}\ \isavar{j}\ {\isadigit{0}}\ {\isacharbrackleft}{\kern0pt}{\isacharbrackright}{\kern0pt}\ \isactrlbold {\isasymcdot}\ \isavar{a}{\isacharparenright}{\kern0pt}\isasep\isanewline%
}%
\SNIP{Hybrids-Paper-Statements:thm:sri-gd-6}{%
{\isasymlbrakk}\isavar{x}\ {\isasymin}\ \isavar{N}{\isacharsemicolon}{\kern0pt}\ \isaconst{sri{\isacharunderscore}{\kern0pt}gd}\ \isavar{slt}\ \isavar{sR}\ \isavar{E}\ \isavar{rk}\ \isavar{ar}\ \isavar{r{\isadigit{0}}{\isachardot}{\kern0pt}{\isadigit{0}}}\ \isavar{{\isasymbeta}}\ \isavar{N}\ {\isacharparenleft}{\kern0pt}\isaconst{insert}\ \isavar{x}\ \isavar{M}{\isacharparenright}{\kern0pt}\ \isavar{t}{\isasymrbrakk}\ {\isasymLongrightarrow}\ \isaconst{sri{\isacharunderscore}{\kern0pt}gd}\ \isavar{slt}\ \isavar{sR}\ \isavar{E}\ \isavar{rk}\ \isavar{ar}\ \isavar{r{\isadigit{0}}{\isachardot}{\kern0pt}{\isadigit{0}}}\ \isavar{{\isasymbeta}}\ \isavar{N}\ \isavar{M}\ {\isacharparenleft}{\kern0pt}\isactrlbold {\isasymnot}\isavar{sR}\ \isavar{r{\isadigit{0}}{\isachardot}{\kern0pt}{\isadigit{0}}}\ \isactrlbold {\isasymcdot}\ \isaconst{trmVar}\ \isavar{x}\ \isactrlbold {\isasymcdot}\ {\isacharparenleft}{\kern0pt}\isactrlbold n\isavar{{\isasymbeta}}{\isacharparenright}{\kern0pt}\ \isactrlbold {\isasymor}\ \isavar{t}{\isacharparenright}{\kern0pt}\isasep\isanewline%
}%
\SNIP{Hybrids-Paper-Statements:thm:sri-gd-7}{%
{\isasymnot}\ \isavar{slt}\ \isavar{r{\isadigit{0}}{\isachardot}{\kern0pt}{\isadigit{0}}}\ \isavar{n}\ \isavar{{\isasymbeta}}\ {\isasymor}\ \isaconst{sri{\isacharunderscore}{\kern0pt}gd}\ \isavar{slt}\ \isavar{sR}\ \isavar{E}\ \isavar{rk}\ \isavar{ar}\ \isavar{r{\isadigit{0}}{\isachardot}{\kern0pt}{\isadigit{0}}}\ \isavar{{\isasymbeta}}\ \isavar{N}\ \isavar{M}\ \isavar{t}\ {\isasymLongrightarrow}\ \isaconst{sri{\isacharunderscore}{\kern0pt}gd}\ \isavar{slt}\ \isavar{sR}\ \isavar{E}\ \isavar{rk}\ \isavar{ar}\ \isavar{r{\isadigit{0}}{\isachardot}{\kern0pt}{\isadigit{0}}}\ \isavar{{\isasymbeta}}\ \isavar{N}\ \isavar{M}\ {\isacharparenleft}{\kern0pt}\isactrlbold {\isasymnot}\isavar{sR}\ \isavar{r{\isadigit{0}}{\isachardot}{\kern0pt}{\isadigit{0}}}\ \isactrlbold {\isasymcdot}\ {\isacharparenleft}{\kern0pt}\isactrlbold n\isavar{n}{\isacharparenright}{\kern0pt}\ \isactrlbold {\isasymcdot}\ {\isacharparenleft}{\kern0pt}\isactrlbold n\isavar{{\isasymbeta}}{\isacharparenright}{\kern0pt}\ \isactrlbold {\isasymor}\ \isavar{t}{\isacharparenright}{\kern0pt}\isasep\isanewline%
}%
\SNIP{Hybrids-Paper-Statements:thm:sri-gd-8}{%
{\isasymlbrakk}\isavar{x}\ {\isasymin}\ \isavar{N}{\isacharsemicolon}{\kern0pt}\ \isaconst{sri{\isacharunderscore}{\kern0pt}low}\ {\isacharparenleft}{\kern0pt}\isavar{slt}\ \isavar{r{\isadigit{0}}{\isachardot}{\kern0pt}{\isadigit{0}}}{\isacharparenright}{\kern0pt}\ \isavar{{\isasymbeta}}\ \isavar{M}\ \isavar{a}{\isacharsemicolon}{\kern0pt}\ \isaconst{sri{\isacharunderscore}{\kern0pt}gd}\ \isavar{slt}\ \isavar{sR}\ \isavar{E}\ \isavar{rk}\ \isavar{ar}\ \isavar{r{\isadigit{0}}{\isachardot}{\kern0pt}{\isadigit{0}}}\ \isavar{{\isasymbeta}}\ \isavar{N}\ {\isacharparenleft}{\kern0pt}\isaconst{insert}\ \isavar{x}\ \isavar{M}{\isacharparenright}{\kern0pt}\ \isavar{t}{\isasymrbrakk}\ {\isasymLongrightarrow}\ \isaconst{sri{\isacharunderscore}{\kern0pt}gd}\ \isavar{slt}\ \isavar{sR}\ \isavar{E}\ \isavar{rk}\ \isavar{ar}\ \isavar{r{\isadigit{0}}{\isachardot}{\kern0pt}{\isadigit{0}}}\ \isavar{{\isasymbeta}}\ \isavar{N}\ \isavar{M}\ {\isacharparenleft}{\kern0pt}\isactrlbold {\isasymnot}\isaconst{trmVar}\ \isavar{x}\ \isactrlbold {\isacharequal}{\kern0pt}\ \isavar{a}\ \isactrlbold {\isasymor}\ \isavar{t}{\isacharparenright}{\kern0pt}\isasep\isanewline%
}%
\SNIP{Hybrids-Paper-Statements:thm:sri-gd-9}{%
{\isasymlbrakk}\isavar{y}\ {\isasymin}\ \isavar{M}{\isacharsemicolon}{\kern0pt}\ {\isasymnot}\ \isavar{slt}\ \isavar{r{\isadigit{0}}{\isachardot}{\kern0pt}{\isadigit{0}}}\ \isavar{m}\ \isavar{{\isasymbeta}}\ {\isasymor}\ \isaconst{sri{\isacharunderscore}{\kern0pt}gd}\ \isavar{slt}\ \isavar{sR}\ \isavar{E}\ \isavar{rk}\ \isavar{ar}\ \isavar{r{\isadigit{0}}{\isachardot}{\kern0pt}{\isadigit{0}}}\ \isavar{{\isasymbeta}}\ \isavar{N}\ \isavar{M}\ \isavar{t}{\isasymrbrakk}\ {\isasymLongrightarrow}\ \isaconst{sri{\isacharunderscore}{\kern0pt}gd}\ \isavar{slt}\ \isavar{sR}\ \isavar{E}\ \isavar{rk}\ \isavar{ar}\ \isavar{r{\isadigit{0}}{\isachardot}{\kern0pt}{\isadigit{0}}}\ \isavar{{\isasymbeta}}\ \isavar{N}\ \isavar{M}\ {\isacharparenleft}{\kern0pt}\isactrlbold {\isasymnot}\isactrlbold n\isavar{m}\ \isactrlbold {\isacharequal}{\kern0pt}\ \isaconst{trmVar}\ \isavar{y}\ \isactrlbold {\isasymor}\ \isavar{t}{\isacharparenright}{\kern0pt}\isasep\isanewline%
}%
\SNIP{Hybrids-Paper-Statements:thm:sri-gd-10}{%
\isavar{m}\ {\isasymnoteq}\ \isavar{n}\ {\isasymor}\ \isaconst{sri{\isacharunderscore}{\kern0pt}gd}\ \isavar{slt}\ \isavar{sR}\ \isavar{E}\ \isavar{rk}\ \isavar{ar}\ \isavar{r{\isadigit{0}}{\isachardot}{\kern0pt}{\isadigit{0}}}\ \isavar{{\isasymbeta}}\ \isavar{N}\ \isavar{M}\ \isavar{t}\ {\isasymLongrightarrow}\ \isaconst{sri{\isacharunderscore}{\kern0pt}gd}\ \isavar{slt}\ \isavar{sR}\ \isavar{E}\ \isavar{rk}\ \isavar{ar}\ \isavar{r{\isadigit{0}}{\isachardot}{\kern0pt}{\isadigit{0}}}\ \isavar{{\isasymbeta}}\ \isavar{N}\ \isavar{M}\ {\isacharparenleft}{\kern0pt}\isactrlbold {\isasymnot}\isactrlbold n\isavar{m}\ \isactrlbold {\isacharequal}{\kern0pt}\ \isactrlbold n\isavar{n}\ \isactrlbold {\isasymor}\ \isavar{t}{\isacharparenright}{\kern0pt}}%
}%
\SNIP{Hybrids-Paper-Statements:thm:sri-tab-scanI-0}{%
\isakeywordONE{thm}\isamarkupfalse%
\ sri{\isacharunderscore}{\kern0pt}tab{\isacharunderscore}{\kern0pt}scanI%
\isanewline%
}%
\SNIP{Hybrids-Paper-Statements:thm:sri-tab-scanI-1}{%
\isa{{\isasymlbrakk}\isaconst{sri{\isacharunderscore}{\kern0pt}ord}\ \isavar{sR}{\isacharsemicolon}{\kern0pt}\ {\isasymAnd}\isabound{k}{\isachardot}{\kern0pt}\ \isabound{k}\ {\isasymin}\ \isavar{E}\ {\isasymLongrightarrow}\ {\isadigit{1}}{\isadigit{0}}\ {\isasymle}\ \isabound{k}{\isacharsemicolon}{\kern0pt}\ {\isasymAnd}\isabound{k}\ \isabound{ts}\ \isabound{{\isasymsigma}}{\isachardot}{\kern0pt}\ {\isasymlbrakk}\isabound{k}\ {\isasymin}\ \isavar{E}{\isacharsemicolon}{\kern0pt}\ \isaconst{length}\ \isabound{ts}\ {\isacharequal}{\kern0pt}\ \isavar{ar}\ \isabound{k}{\isasymrbrakk}\ {\isasymLongrightarrow}\ \isabound{{\isasymsigma}}\ {\isasymdownharpoonleft}\ \isavar{ante}\ \isabound{k}\ \isabound{ts}\ {\isacharequal}{\kern0pt}\ \isavar{ante}\ \isabound{k}\ {\isacharparenleft}{\kern0pt}\isaconst{map}\ {\isacharparenleft}{\kern0pt}{\isacharparenleft}{\kern0pt}{\isasymdownharpoonleft}{\isacharparenright}{\kern0pt}\ \isabound{{\isasymsigma}}{\isacharparenright}{\kern0pt}\ \isabound{ts}{\isacharparenright}{\kern0pt}{\isacharsemicolon}{\kern0pt}\ {\isasymAnd}\isabound{k}\ \isabound{ts}{\isachardot}{\kern0pt}\ {\isasymlbrakk}\isabound{k}\ {\isasymin}\ \isavar{E}{\isacharsemicolon}{\kern0pt}\ \isaconst{length}\ \isabound{ts}\ {\isacharequal}{\kern0pt}\ \isavar{ar}\ \isabound{k}{\isacharsemicolon}{\kern0pt}\ {\isasymforall}\isabound{t}{\isasymin}\isaconst{set}\ \isabound{ts}{\isachardot}{\kern0pt}\ \isaconst{wftx}\ \isavar{E}\ \isabound{t}{\isasymrbrakk}\ {\isasymLongrightarrow}\ \isaconst{wftx}\ \isavar{E}\ {\isacharparenleft}{\kern0pt}\isavar{ante}\ \isabound{k}\ \isabound{ts}{\isacharparenright}{\kern0pt}{\isacharsemicolon}{\kern0pt}\ {\isasymAnd}\isabound{k}\ \isabound{ts}{\isachardot}{\kern0pt}\ {\isasymlbrakk}\isabound{k}\ {\isasymin}\ \isavar{E}{\isacharsemicolon}{\kern0pt}\ \isaconst{length}\ \isabound{ts}\ {\isacharequal}{\kern0pt}\ \isavar{ar}\ \isabound{k}{\isacharsemicolon}{\kern0pt}\ {\isasymforall}\isabound{t}{\isasymin}\isaconst{set}\ \isabound{ts}{\isachardot}{\kern0pt}\ \isaconst{sri{\isacharunderscore}{\kern0pt}ok}\ \isavar{E}\ {\isacharparenleft}{\kern0pt}{\isasymlambda}\isabound{j}{\isachardot}{\kern0pt}\ \isavar{lv}\ \isabound{j}\ {\isacharless}{\kern0pt}\ \isavar{lv}\ \isabound{k}{\isacharparenright}{\kern0pt}\ \isabound{t}{\isasymrbrakk}\ {\isasymLongrightarrow}\ \isaconst{sri{\isacharunderscore}{\kern0pt}ok}\ \isavar{E}\ {\isacharparenleft}{\kern0pt}{\isasymlambda}\isabound{j}{\isachardot}{\kern0pt}\ \isavar{lv}\ \isabound{j}\ {\isacharless}{\kern0pt}\ \isavar{lv}\ \isabound{k}{\isacharparenright}{\kern0pt}\ {\isacharparenleft}{\kern0pt}\isavar{ante}\ \isabound{k}\ \isabound{ts}{\isacharparenright}{\kern0pt}{\isasymrbrakk}\ {\isasymLongrightarrow}\ \isaconst{sri{\isacharunderscore}{\kern0pt}tab}\ \isavar{slt}\ \isavar{sR}\ \isavar{E}\ \isavar{ar}\ \isavar{lv}\ \isavar{ante}}%
}%
\SNIP{Hybrids-Paper-Statements:thm:sri-tab-lvI-0}{%
\isakeywordONE{thm}\isamarkupfalse%
\ sri{\isacharunderscore}{\kern0pt}tab{\isacharunderscore}{\kern0pt}lvI%
\isanewline%
}%
\SNIP{Hybrids-Paper-Statements:thm:sri-tab-lvI-1}{%
\isa{{\isasymlbrakk}\isaconst{sri{\isacharunderscore}{\kern0pt}ord}\ \isavar{sR}{\isacharsemicolon}{\kern0pt}\ {\isasymAnd}\isabound{k}{\isachardot}{\kern0pt}\ \isabound{k}\ {\isasymin}\ \isavar{E}\ {\isasymLongrightarrow}\ {\isadigit{1}}{\isadigit{0}}\ {\isasymle}\ \isabound{k}{\isacharsemicolon}{\kern0pt}\ {\isasymAnd}\isabound{k}\ \isabound{ts}\ \isabound{{\isasymsigma}}{\isachardot}{\kern0pt}\ {\isasymlbrakk}\isabound{k}\ {\isasymin}\ \isavar{E}{\isacharsemicolon}{\kern0pt}\ \isaconst{length}\ \isabound{ts}\ {\isacharequal}{\kern0pt}\ \isavar{ar}\ \isabound{k}{\isasymrbrakk}\ {\isasymLongrightarrow}\ \isabound{{\isasymsigma}}\ {\isasymdownharpoonleft}\ \isavar{ante}\ \isabound{k}\ \isabound{ts}\ {\isacharequal}{\kern0pt}\ \isavar{ante}\ \isabound{k}\ {\isacharparenleft}{\kern0pt}\isaconst{map}\ {\isacharparenleft}{\kern0pt}{\isacharparenleft}{\kern0pt}{\isasymdownharpoonleft}{\isacharparenright}{\kern0pt}\ \isabound{{\isasymsigma}}{\isacharparenright}{\kern0pt}\ \isabound{ts}{\isacharparenright}{\kern0pt}{\isacharsemicolon}{\kern0pt}\ {\isasymAnd}\isabound{k}\ \isabound{ts}{\isachardot}{\kern0pt}\ {\isasymlbrakk}\isabound{k}\ {\isasymin}\ \isavar{E}{\isacharsemicolon}{\kern0pt}\ \isaconst{length}\ \isabound{ts}\ {\isacharequal}{\kern0pt}\ \isavar{ar}\ \isabound{k}{\isacharsemicolon}{\kern0pt}\ {\isasymforall}\isabound{t}{\isasymin}\isaconst{set}\ \isabound{ts}{\isachardot}{\kern0pt}\ \isaconst{wftx}\ \isavar{E}\ \isabound{t}{\isasymrbrakk}\ {\isasymLongrightarrow}\ \isaconst{wftx}\ \isavar{E}\ {\isacharparenleft}{\kern0pt}\isavar{ante}\ \isabound{k}\ \isabound{ts}{\isacharparenright}{\kern0pt}{\isacharsemicolon}{\kern0pt}\ {\isasymAnd}\isabound{k}\ \isabound{ts}{\isachardot}{\kern0pt}\ {\isasymlbrakk}\isabound{k}\ {\isasymin}\ \isavar{E}{\isacharsemicolon}{\kern0pt}\ \isaconst{length}\ \isabound{ts}\ {\isacharequal}{\kern0pt}\ \isavar{ar}\ \isabound{k}{\isacharsemicolon}{\kern0pt}\ {\isasymforall}\isabound{t}{\isasymin}\isaconst{set}\ \isabound{ts}{\isachardot}{\kern0pt}\ \isaconst{sri{\isacharunderscore}{\kern0pt}ok}\ \isavar{E}\ {\isacharparenleft}{\kern0pt}{\isasymlambda}\isabound{j}{\isachardot}{\kern0pt}\ \isavar{lv}\ \isabound{j}\ {\isacharless}{\kern0pt}\ \isavar{lv}\ \isabound{k}{\isacharparenright}{\kern0pt}\ \isabound{t}{\isasymrbrakk}\ {\isasymLongrightarrow}\ \isaconst{sri{\isacharunderscore}{\kern0pt}ok}\ \isavar{E}\ {\isacharparenleft}{\kern0pt}{\isasymlambda}\isabound{j}{\isachardot}{\kern0pt}\ \isavar{lv}\ \isabound{j}\ {\isacharless}{\kern0pt}\ \isavar{lv}\ \isabound{k}{\isacharparenright}{\kern0pt}\ {\isacharparenleft}{\kern0pt}\isavar{ante}\ \isabound{k}\ \isabound{ts}{\isacharparenright}{\kern0pt}{\isasymrbrakk}\ {\isasymLongrightarrow}\ \isaconst{sri{\isacharunderscore}{\kern0pt}tab{\isacharunderscore}{\kern0pt}lv}\ \isavar{slt}\ \isavar{sR}\ \isavar{E}\ \isavar{ar}\ \isavar{lv}\ \isavar{ante}}%
}%
\SNIP{Hybrids-Paper-Statements:thm:grk-tab-lv-0}{%
\isakeywordONE{thm}\isamarkupfalse%
\ grk{\isacharunderscore}{\kern0pt}tab{\isacharunderscore}{\kern0pt}lv%
\isanewline%
}%
\SNIP{Hybrids-Paper-Statements:thm:grk-tab-lv-1}{%
\isa{\isaconst{sri{\isacharunderscore}{\kern0pt}ord}\ \isavar{sR}\ {\isasymLongrightarrow}\ \isaconst{sri{\isacharunderscore}{\kern0pt}tab{\isacharunderscore}{\kern0pt}lv}\ \isavar{slt}\ \isavar{sR}\ \isaconst{grk{\isacharunderscore}{\kern0pt}E}\ \isaconst{grk{\isacharunderscore}{\kern0pt}ar}\ \isaconst{grk{\isacharunderscore}{\kern0pt}lv}\ \isaconst{grk{\isacharunderscore}{\kern0pt}ante}}%
}%
\SNIP{Hybrids-Paper-Statements:thm:rku-tab-lv-0}{%
\isakeywordONE{thm}\isamarkupfalse%
\ rku{\isacharunderscore}{\kern0pt}tab{\isacharunderscore}{\kern0pt}lv%
\isanewline%
}%
\SNIP{Hybrids-Paper-Statements:thm:rku-tab-lv-1}{%
\isa{\isaconst{sri{\isacharunderscore}{\kern0pt}ord}\ \isavar{sR}\ {\isasymLongrightarrow}\ \isaconst{sri{\isacharunderscore}{\kern0pt}tab{\isacharunderscore}{\kern0pt}lv}\ \isavar{slt}\ \isavar{sR}\ \isaconst{rku{\isacharunderscore}{\kern0pt}E}\ \isaconst{rku{\isacharunderscore}{\kern0pt}ar}\ \isaconst{rku{\isacharunderscore}{\kern0pt}lv}\ \isaconst{rku{\isacharunderscore}{\kern0pt}ante}}%
}%
\SNIP{Hybrids-Paper-Statements:thm:sri-bad-not-gd-0}{%
\isakeywordONE{thm}\isamarkupfalse%
\ sri{\isacharunderscore}{\kern0pt}bad{\isacharunderscore}{\kern0pt}not{\isacharunderscore}{\kern0pt}gd%
\isanewline%
}%
\SNIP{Hybrids-Paper-Statements:thm:sri-bad-not-gd-1}{%
\isa{{\isasymnot}\ \isavar{slt}\ {\isacharparenleft}{\kern0pt}\isavar{rk}\ {\isadigit{1}}{\isadigit{0}}{\isacharparenright}{\kern0pt}\ \isavar{n}\ \isavar{n}\ {\isasymLongrightarrow}\ {\isasymnot}\ \isaconst{sri{\isacharunderscore}{\kern0pt}gd}\ \isavar{slt}\ \isavar{sR}\ {\isacharbraceleft}{\kern0pt}{\isadigit{1}}{\isadigit{0}}{\isacharbraceright}{\kern0pt}\ \isavar{rk}\ {\isacharparenleft}{\kern0pt}{\isasymlambda}{\isacharunderscore}{\kern0pt}{\isachardot}{\kern0pt}\ {\isadigit{1}}{\isacharparenright}{\kern0pt}\ {\isacharparenleft}{\kern0pt}\isavar{rk}\ {\isadigit{1}}{\isadigit{0}}{\isacharparenright}{\kern0pt}\ \isavar{n}\ {\isacharbraceleft}{\kern0pt}{\isacharbraceright}{\kern0pt}\ {\isacharbraceleft}{\kern0pt}{\isacharbraceright}{\kern0pt}\ {\isacharparenleft}{\kern0pt}\isaconst{sri{\isacharunderscore}{\kern0pt}bad{\isacharunderscore}{\kern0pt}ante}\ {\isadigit{1}}{\isadigit{0}}\ {\isacharbrackleft}{\kern0pt}\isactrlbold n\isavar{n}{\isacharbrackright}{\kern0pt}{\isacharparenright}{\kern0pt}}%
}%
\SNIP{Hybrids-Paper-Statements:thm:sri-accPhi-def-0}{%
\isakeywordONE{thm}\isamarkupfalse%
\ sri{\isacharunderscore}{\kern0pt}accPhi{\isacharunderscore}{\kern0pt}def%
\isanewline%
}%
\SNIP{Hybrids-Paper-Statements:thm:sri-accPhi-def-1}{%
\isa{\isaconst{sri{\isacharunderscore}{\kern0pt}accPhi}\ \isavar{sR}\ {\isasymequiv}\ \isactrlbold A\ \isactrlbold {\isasymcdot}\ {\isacharparenleft}{\kern0pt}\isactrlbold {\isasymlambda}{\isacharparenleft}{\kern0pt}\isactrlbold {\isasymnot}\isaconst{lift}\ {\isadigit{0}}\ {\isadigit{3}}\ \isavar{sR}\ \isactrlbold {\isasymcdot}\ \isactrlbold v\isactrlsub {\isadigit{0}}\ \isactrlbold {\isasymcdot}\ \isaconst{trmVar}\ {\isadigit{1}}\ \isactrlbold {\isasymor}\ \isaconst{trmVar}\ {\isadigit{2}}\ \isactrlbold {\isasymcdot}\ \isactrlbold v\isactrlsub {\isadigit{0}}{\isacharparenright}{\kern0pt}{\isacharparenright}{\kern0pt}}%
}%
\SNIP{Hybrids-Paper-Statements:thm:sri-acc-def-0}{%
\isakeywordONE{thm}\isamarkupfalse%
\ sri{\isacharunderscore}{\kern0pt}acc{\isacharunderscore}{\kern0pt}def%
\isanewline%
}%
\SNIP{Hybrids-Paper-Statements:thm:sri-acc-def-1}{%
\isa{\isaconst{sri{\isacharunderscore}{\kern0pt}acc}\ \isavar{sR}\ {\isasymequiv}\ \isaconst{trmFix}\ {\isacharparenleft}{\kern0pt}\isactrlbold {\isasymlambda}{\isacharparenleft}{\kern0pt}\isactrlbold {\isasymlambda}\isaconst{sri{\isacharunderscore}{\kern0pt}accPhi}\ \isavar{sR}{\isacharparenright}{\kern0pt}{\isacharparenright}{\kern0pt}}%
}%
\SNIP{Hybrids-Paper-Statements:thm:sri-ltR-def-0}{%
\isakeywordONE{thm}\isamarkupfalse%
\ sri{\isacharunderscore}{\kern0pt}ltR{\isacharunderscore}{\kern0pt}def%
\isanewline%
}%
\SNIP{Hybrids-Paper-Statements:thm:sri-ltR-def-1}{%
\isa{\isaconst{sri{\isacharunderscore}{\kern0pt}ltR}\ {\isasymequiv}\ \isactrlbold {\isasymlambda}{\isacharparenleft}{\kern0pt}\isactrlbold {\isasymlambda}\isaconst{sri{\isacharunderscore}{\kern0pt}ltT}\ {\isacharparenleft}{\kern0pt}\isaconst{trmVar}\ {\isadigit{1}}{\isacharparenright}{\kern0pt}\ \isactrlbold v\isactrlsub {\isadigit{0}}{\isacharparenright}{\kern0pt}}%
}%
\SNIP{Hybrids-Paper-Statements:thm:sri-ltR-wosr-0}{%
\isakeywordONE{thm}\isamarkupfalse%
\ sri{\isacharunderscore}{\kern0pt}ltR{\isacharunderscore}{\kern0pt}wosr%
\isanewline%
}%
\SNIP{Hybrids-Paper-Statements:thm:sri-ltR-wosr-1}{%
\isa{{\isasymexists}\isabound{s}{\isachardot}{\kern0pt}\ \isaconst{wosr}\ \isabound{s}\ {\isacharparenleft}{\kern0pt}\isaconst{sri{\isacharunderscore}{\kern0pt}ltR}\ \isactrlbold {\isasymcdot}\ {\isacharparenleft}{\kern0pt}\isactrlbold n\isavar{a}{\isacharparenright}{\kern0pt}\ \isactrlbold {\isasymcdot}\ {\isacharparenleft}{\kern0pt}\isactrlbold n\isavar{b}{\isacharparenright}{\kern0pt}{\isacharparenright}{\kern0pt}\ {\isasymlbrace}\isavar{a}\ {\isacharless}{\kern0pt}\ \isavar{b}{\isasymrbrace}}%
}%
\SNIP{Hybrids-Paper-Statements:thm:sri-ord-num-0}{%
\isakeywordONE{thm}\isamarkupfalse%
\ sri{\isacharunderscore}{\kern0pt}ord{\isacharunderscore}{\kern0pt}num%
\isanewline%
}%
\SNIP{Hybrids-Paper-Statements:thm:sri-ord-num-1}{%
\isa{\isaconst{sri{\isacharunderscore}{\kern0pt}ord}\ \isaconst{sri{\isacharunderscore}{\kern0pt}nR}}%
}%
\SNIP{Hybrids-Paper-Statements:thm:sri-tab-numI-0}{%
\isakeywordONE{thm}\isamarkupfalse%
\ sri{\isacharunderscore}{\kern0pt}tab{\isacharunderscore}{\kern0pt}numI%
\isanewline%
}%
\SNIP{Hybrids-Paper-Statements:thm:sri-tab-numI-1}{%
\isa{{\isasymlbrakk}{\isasymAnd}\isabound{k}{\isachardot}{\kern0pt}\ \isabound{k}\ {\isasymin}\ \isavar{E}\ {\isasymLongrightarrow}\ {\isadigit{1}}{\isadigit{0}}\ {\isasymle}\ \isabound{k}{\isacharsemicolon}{\kern0pt}\ {\isasymAnd}\isabound{k}\ \isabound{ts}\ \isabound{{\isasymsigma}}{\isachardot}{\kern0pt}\ {\isasymlbrakk}\isabound{k}\ {\isasymin}\ \isavar{E}{\isacharsemicolon}{\kern0pt}\ \isaconst{length}\ \isabound{ts}\ {\isacharequal}{\kern0pt}\ \isavar{ar}\ \isabound{k}{\isasymrbrakk}\ {\isasymLongrightarrow}\ \isabound{{\isasymsigma}}\ {\isasymdownharpoonleft}\ \isavar{ante}\ \isabound{k}\ \isabound{ts}\ {\isacharequal}{\kern0pt}\ \isavar{ante}\ \isabound{k}\ {\isacharparenleft}{\kern0pt}\isaconst{map}\ {\isacharparenleft}{\kern0pt}{\isacharparenleft}{\kern0pt}{\isasymdownharpoonleft}{\isacharparenright}{\kern0pt}\ \isabound{{\isasymsigma}}{\isacharparenright}{\kern0pt}\ \isabound{ts}{\isacharparenright}{\kern0pt}{\isacharsemicolon}{\kern0pt}\ {\isasymAnd}\isabound{k}\ \isabound{ts}{\isachardot}{\kern0pt}\ {\isasymlbrakk}\isabound{k}\ {\isasymin}\ \isavar{E}{\isacharsemicolon}{\kern0pt}\ \isaconst{length}\ \isabound{ts}\ {\isacharequal}{\kern0pt}\ \isavar{ar}\ \isabound{k}{\isacharsemicolon}{\kern0pt}\ {\isasymforall}\isabound{t}{\isasymin}\isaconst{set}\ \isabound{ts}{\isachardot}{\kern0pt}\ \isaconst{wftx}\ \isavar{E}\ \isabound{t}{\isasymrbrakk}\ {\isasymLongrightarrow}\ \isaconst{wftx}\ \isavar{E}\ {\isacharparenleft}{\kern0pt}\isavar{ante}\ \isabound{k}\ \isabound{ts}{\isacharparenright}{\kern0pt}{\isacharsemicolon}{\kern0pt}\ {\isasymAnd}\isabound{k}\ \isabound{ns}{\isachardot}{\kern0pt}\ {\isasymlbrakk}\isabound{k}\ {\isasymin}\ \isavar{E}{\isacharsemicolon}{\kern0pt}\ \isaconst{length}\ \isabound{ns}\ {\isacharequal}{\kern0pt}\ \isavar{ar}\ \isabound{k}{\isasymrbrakk}\ {\isasymLongrightarrow}\ \isaconst{sri{\isacharunderscore}{\kern0pt}gd}\ \isaconst{sri{\isacharunderscore}{\kern0pt}nlt}\ \isaconst{sri{\isacharunderscore}{\kern0pt}nR}\ \isavar{E}\ \isavar{lv}\ \isavar{ar}\ {\isacharparenleft}{\kern0pt}\isavar{lv}\ \isabound{k}{\isacharparenright}{\kern0pt}\ {\isacharparenleft}{\kern0pt}if\ {\isadigit{0}}\ {\isacharless}{\kern0pt}\ \isavar{ar}\ \isabound{k}\ then\ \isaconst{hd}\ \isabound{ns}\ else\ {\isadigit{0}}{\isacharparenright}{\kern0pt}\ {\isacharbraceleft}{\kern0pt}{\isacharbraceright}{\kern0pt}\ {\isacharbraceleft}{\kern0pt}{\isacharbraceright}{\kern0pt}\ {\isacharparenleft}{\kern0pt}\isavar{ante}\ \isabound{k}\ {\isacharparenleft}{\kern0pt}\isaconst{map}\ \isaconst{trm{\isacharunderscore}{\kern0pt}num}\ \isabound{ns}{\isacharparenright}{\kern0pt}{\isacharparenright}{\kern0pt}{\isasymrbrakk}\ {\isasymLongrightarrow}\ \isaconst{sri{\isacharunderscore}{\kern0pt}tab}\ \isaconst{sri{\isacharunderscore}{\kern0pt}nlt}\ \isaconst{sri{\isacharunderscore}{\kern0pt}nR}\ \isavar{E}\ \isavar{ar}\ \isavar{lv}\ \isavar{ante}}%
}%
\SNIP{Hybrids-Paper-Statements:thm:sri-tab-wfI-0}{%
\isakeywordONE{thm}\isamarkupfalse%
\ sri{\isacharunderscore}{\kern0pt}tab{\isacharunderscore}{\kern0pt}wfI%
\isanewline%
}%
\SNIP{Hybrids-Paper-Statements:thm:sri-tab-wfI-1}{%
\isa{{\isasymlbrakk}\isaconst{sri{\isacharunderscore}{\kern0pt}ord}\ \isavar{sR}{\isacharsemicolon}{\kern0pt}\ {\isasymAnd}\isabound{r}{\isachardot}{\kern0pt}\ \isaconst{wf{\isacharunderscore}{\kern0pt}on}\ \isactrlbold {\isasymnat}\ {\isacharbraceleft}{\kern0pt}{\isacharparenleft}{\kern0pt}\isabound{x}{\isacharcomma}{\kern0pt}\ \isabound{y}{\isacharparenright}{\kern0pt}{\isachardot}{\kern0pt}\ \isavar{slt}\ \isabound{r}\ \isabound{x}\ \isabound{y}{\isacharbraceright}{\kern0pt}{\isacharsemicolon}{\kern0pt}\ {\isasymAnd}\isabound{k}{\isachardot}{\kern0pt}\ \isabound{k}\ {\isasymin}\ \isavar{E}\ {\isasymLongrightarrow}\ {\isadigit{1}}{\isadigit{0}}\ {\isasymle}\ \isabound{k}{\isacharsemicolon}{\kern0pt}\ {\isasymAnd}\isabound{k}\ \isabound{ts}\ \isabound{{\isasymsigma}}{\isachardot}{\kern0pt}\ {\isasymlbrakk}\isabound{k}\ {\isasymin}\ \isavar{E}{\isacharsemicolon}{\kern0pt}\ \isaconst{length}\ \isabound{ts}\ {\isacharequal}{\kern0pt}\ \isavar{ar}\ \isabound{k}{\isasymrbrakk}\ {\isasymLongrightarrow}\ \isabound{{\isasymsigma}}\ {\isasymdownharpoonleft}\ \isavar{ante}\ \isabound{k}\ \isabound{ts}\ {\isacharequal}{\kern0pt}\ \isavar{ante}\ \isabound{k}\ {\isacharparenleft}{\kern0pt}\isaconst{map}\ {\isacharparenleft}{\kern0pt}{\isacharparenleft}{\kern0pt}{\isasymdownharpoonleft}{\isacharparenright}{\kern0pt}\ \isabound{{\isasymsigma}}{\isacharparenright}{\kern0pt}\ \isabound{ts}{\isacharparenright}{\kern0pt}{\isacharsemicolon}{\kern0pt}\ {\isasymAnd}\isabound{k}\ \isabound{ts}{\isachardot}{\kern0pt}\ {\isasymlbrakk}\isabound{k}\ {\isasymin}\ \isavar{E}{\isacharsemicolon}{\kern0pt}\ \isaconst{length}\ \isabound{ts}\ {\isacharequal}{\kern0pt}\ \isavar{ar}\ \isabound{k}{\isacharsemicolon}{\kern0pt}\ {\isasymforall}\isabound{t}{\isasymin}\isaconst{set}\ \isabound{ts}{\isachardot}{\kern0pt}\ \isaconst{wftx}\ \isavar{E}\ \isabound{t}{\isasymrbrakk}\ {\isasymLongrightarrow}\ \isaconst{wftx}\ \isavar{E}\ {\isacharparenleft}{\kern0pt}\isavar{ante}\ \isabound{k}\ \isabound{ts}{\isacharparenright}{\kern0pt}{\isacharsemicolon}{\kern0pt}\ {\isasymAnd}\isabound{k}\ \isabound{ns}{\isachardot}{\kern0pt}\ {\isasymlbrakk}\isabound{k}\ {\isasymin}\ \isavar{E}{\isacharsemicolon}{\kern0pt}\ \isaconst{length}\ \isabound{ns}\ {\isacharequal}{\kern0pt}\ \isavar{ar}\ \isabound{k}{\isasymrbrakk}\ {\isasymLongrightarrow}\ \isaconst{sri{\isacharunderscore}{\kern0pt}gd}\ \isavar{slt}\ \isavar{sR}\ \isavar{E}\ \isavar{lv}\ \isavar{ar}\ {\isacharparenleft}{\kern0pt}\isavar{lv}\ \isabound{k}{\isacharparenright}{\kern0pt}\ {\isacharparenleft}{\kern0pt}if\ {\isadigit{0}}\ {\isacharless}{\kern0pt}\ \isavar{ar}\ \isabound{k}\ then\ \isaconst{hd}\ \isabound{ns}\ else\ {\isadigit{0}}{\isacharparenright}{\kern0pt}\ {\isacharbraceleft}{\kern0pt}{\isacharbraceright}{\kern0pt}\ {\isacharbraceleft}{\kern0pt}{\isacharbraceright}{\kern0pt}\ {\isacharparenleft}{\kern0pt}\isavar{ante}\ \isabound{k}\ {\isacharparenleft}{\kern0pt}\isaconst{map}\ \isaconst{trm{\isacharunderscore}{\kern0pt}num}\ \isabound{ns}{\isacharparenright}{\kern0pt}{\isacharparenright}{\kern0pt}{\isasymrbrakk}\ {\isasymLongrightarrow}\ \isaconst{sri{\isacharunderscore}{\kern0pt}tab}\ \isavar{slt}\ \isavar{sR}\ \isavar{E}\ \isavar{ar}\ \isavar{lv}\ \isavar{ante}}%
}%
\SNIP{Hybrids-Paper-Statements:thm:sri-lex-num-0}{%
\isakeywordONE{thm}\isamarkupfalse%
\ sri{\isacharunderscore}{\kern0pt}lex{\isacharunderscore}{\kern0pt}num%
\isanewline%
}%
\SNIP{Hybrids-Paper-Statements:thm:sri-lex-num-1}{%
\isa{\isaconst{sri{\isacharunderscore}{\kern0pt}ord{\isachardot}{\kern0pt}sri{\isacharunderscore}{\kern0pt}lex}\ \isaconst{sri{\isacharunderscore}{\kern0pt}nlt}\ {\isacharequal}{\kern0pt}\ \isaconst{less{\isacharunderscore}{\kern0pt}than}\ {\isacharless}{\kern0pt}{\isacharasterisk}{\kern0pt}lex{\isacharasterisk}{\kern0pt}{\isachargreater}{\kern0pt}\ \isaconst{less{\isacharunderscore}{\kern0pt}than}}%
}%
\SNIP{Hybrids-Paper-Statements:thm:sri-ordv-num-0}{%
\isakeywordONE{thm}\isamarkupfalse%
\ sri{\isacharunderscore}{\kern0pt}ordv{\isacharunderscore}{\kern0pt}num%
\isanewline%
}%
\SNIP{Hybrids-Paper-Statements:thm:sri-ordv-num-1}{%
\isa{\isaconst{sri{\isacharunderscore}{\kern0pt}ordv}\ \isaconst{sri{\isacharunderscore}{\kern0pt}nlt}\ \isaconst{sri{\isacharunderscore}{\kern0pt}nR}}%
}%
\SNIP{Hybrids-Paper-Statements:thm:sri-ord-mix-0}{%
\isakeywordONE{thm}\isamarkupfalse%
\ sri{\isacharunderscore}{\kern0pt}ord{\isacharunderscore}{\kern0pt}mix%
\isanewline%
}%
\SNIP{Hybrids-Paper-Statements:thm:sri-ord-mix-1}{%
\isa{{\isasymlbrakk}\isaconst{sri{\isacharunderscore}{\kern0pt}ord}\ \isavar{sR{\isadigit{1}}{\isachardot}{\kern0pt}{\isadigit{0}}}{\isacharsemicolon}{\kern0pt}\ \isaconst{sri{\isacharunderscore}{\kern0pt}ord}\ \isavar{sR{\isadigit{2}}{\isachardot}{\kern0pt}{\isadigit{0}}}{\isasymrbrakk}\ {\isasymLongrightarrow}\ \isaconst{sri{\isacharunderscore}{\kern0pt}ord}\ {\isacharparenleft}{\kern0pt}\isaconst{sri{\isacharunderscore}{\kern0pt}mix}\ \isavar{P}\ \isavar{sR{\isadigit{1}}{\isachardot}{\kern0pt}{\isadigit{0}}}\ \isavar{sR{\isadigit{2}}{\isachardot}{\kern0pt}{\isadigit{0}}}{\isacharparenright}{\kern0pt}}%
}%
\SNIP{Hybrids-Paper-Statements:thm:sri-ordv-mix-0}{%
\isakeywordONE{thm}\isamarkupfalse%
\ sri{\isacharunderscore}{\kern0pt}ordv{\isacharunderscore}{\kern0pt}mix%
\isanewline%
}%
\SNIP{Hybrids-Paper-Statements:thm:sri-ordv-mix-1}{%
\isa{{\isasymlbrakk}\isaconst{sri{\isacharunderscore}{\kern0pt}ordv}\ \isavar{slt{\isadigit{1}}{\isachardot}{\kern0pt}{\isadigit{0}}}\ \isavar{sR{\isadigit{1}}{\isachardot}{\kern0pt}{\isadigit{0}}}{\isacharsemicolon}{\kern0pt}\ \isaconst{sri{\isacharunderscore}{\kern0pt}ordv}\ \isavar{slt{\isadigit{2}}{\isachardot}{\kern0pt}{\isadigit{0}}}\ \isavar{sR{\isadigit{2}}{\isachardot}{\kern0pt}{\isadigit{0}}}{\isasymrbrakk}\ {\isasymLongrightarrow}\ \isaconst{sri{\isacharunderscore}{\kern0pt}ordv}\ {\isacharparenleft}{\kern0pt}\isaconst{sri{\isacharunderscore}{\kern0pt}mix}\ \isavar{P}\ \isavar{slt{\isadigit{1}}{\isachardot}{\kern0pt}{\isadigit{0}}}\ \isavar{slt{\isadigit{2}}{\isachardot}{\kern0pt}{\isadigit{0}}}{\isacharparenright}{\kern0pt}\ {\isacharparenleft}{\kern0pt}\isaconst{sri{\isacharunderscore}{\kern0pt}mix}\ \isavar{P}\ \isavar{sR{\isadigit{1}}{\isachardot}{\kern0pt}{\isadigit{0}}}\ \isavar{sR{\isadigit{2}}{\isachardot}{\kern0pt}{\isadigit{0}}}{\isacharparenright}{\kern0pt}}%
}%
\SNIP{Hybrids-Paper-Statements:thm:sri-gd-pkg-cong-0}{%
\isakeywordONE{thm}\isamarkupfalse%
\ sri{\isacharunderscore}{\kern0pt}gd{\isacharunderscore}{\kern0pt}pkg{\isacharunderscore}{\kern0pt}cong%
\isanewline%
}%
\SNIP{Hybrids-Paper-Statements:thm:sri-gd-pkg-cong-1}{%
\isa{{\isasymlbrakk}\isaconst{sri{\isacharunderscore}{\kern0pt}gd}\ \isavar{slt}\ \isavar{sR}\ \isavar{E}\ \isavar{rk}\ \isavar{ar}\ \isavar{r{\isadigit{0}}{\isachardot}{\kern0pt}{\isadigit{0}}}\ \isavar{{\isasymbeta}}\ \isavar{N}\ \isavar{M}\ \isavar{t}{\isacharsemicolon}{\kern0pt}\ \isavar{slt{\isacharprime}{\kern0pt}}\ \isavar{r{\isadigit{0}}{\isachardot}{\kern0pt}{\isadigit{0}}}\ {\isacharequal}{\kern0pt}\ \isavar{slt}\ \isavar{r{\isadigit{0}}{\isachardot}{\kern0pt}{\isadigit{0}}}{\isacharsemicolon}{\kern0pt}\ \isavar{sR{\isacharprime}{\kern0pt}}\ \isavar{r{\isadigit{0}}{\isachardot}{\kern0pt}{\isadigit{0}}}\ {\isacharequal}{\kern0pt}\ \isavar{sR}\ \isavar{r{\isadigit{0}}{\isachardot}{\kern0pt}{\isadigit{0}}}{\isasymrbrakk}\ {\isasymLongrightarrow}\ \isaconst{sri{\isacharunderscore}{\kern0pt}gd}\ \isavar{slt{\isacharprime}{\kern0pt}}\ \isavar{sR{\isacharprime}{\kern0pt}}\ \isavar{E}\ \isavar{rk}\ \isavar{ar}\ \isavar{r{\isadigit{0}}{\isachardot}{\kern0pt}{\isadigit{0}}}\ \isavar{{\isasymbeta}}\ \isavar{N}\ \isavar{M}\ \isavar{t}}%
}%
\SNIP{Hybrids-Paper-Statements:thm:sri-tab-pkg-cong-0}{%
\isakeywordONE{thm}\isamarkupfalse%
\ sri{\isacharunderscore}{\kern0pt}tab{\isacharunderscore}{\kern0pt}pkg{\isacharunderscore}{\kern0pt}cong%
\isanewline%
}%
\SNIP{Hybrids-Paper-Statements:thm:sri-tab-pkg-cong-1}{%
\isa{{\isasymlbrakk}\isaconst{sri{\isacharunderscore}{\kern0pt}tab}\ \isavar{slt}\ \isavar{sR}\ \isavar{E}\ \isavar{ar}\ \isavar{lv}\ \isavar{ante}{\isacharsemicolon}{\kern0pt}\ \isaconst{sri{\isacharunderscore}{\kern0pt}ord}\ \isavar{sR{\isacharprime}{\kern0pt}}{\isacharsemicolon}{\kern0pt}\ {\isasymAnd}\isabound{r}{\isachardot}{\kern0pt}\ \isabound{r}\ {\isasymin}\ \isavar{lv}\ {\isacharbackquote}{\kern0pt}\ \isavar{E}\ {\isasymLongrightarrow}\ \isavar{slt{\isacharprime}{\kern0pt}}\ \isabound{r}\ {\isacharequal}{\kern0pt}\ \isavar{slt}\ \isabound{r}{\isacharsemicolon}{\kern0pt}\ {\isasymAnd}\isabound{r}{\isachardot}{\kern0pt}\ \isabound{r}\ {\isasymin}\ \isavar{lv}\ {\isacharbackquote}{\kern0pt}\ \isavar{E}\ {\isasymLongrightarrow}\ \isavar{sR{\isacharprime}{\kern0pt}}\ \isabound{r}\ {\isacharequal}{\kern0pt}\ \isavar{sR}\ \isabound{r}{\isasymrbrakk}\ {\isasymLongrightarrow}\ \isaconst{sri{\isacharunderscore}{\kern0pt}tab}\ \isavar{slt{\isacharprime}{\kern0pt}}\ \isavar{sR{\isacharprime}{\kern0pt}}\ \isavar{E}\ \isavar{ar}\ \isavar{lv}\ \isavar{ante}}%
}%
\SNIP{Hybrids-Paper-Statements:thm:sri-un-tab-mix-0}{%
\isakeywordONE{thm}\isamarkupfalse%
\ sri{\isacharunderscore}{\kern0pt}un{\isacharunderscore}{\kern0pt}tab{\isacharunderscore}{\kern0pt}mix%
\isanewline%
}%
\SNIP{Hybrids-Paper-Statements:thm:sri-un-tab-mix-1}{%
\isa{{\isasymlbrakk}\isaconst{sri{\isacharunderscore}{\kern0pt}tab}\ \isavar{slt{\isadigit{1}}{\isachardot}{\kern0pt}{\isadigit{0}}}\ \isavar{sR{\isadigit{1}}{\isachardot}{\kern0pt}{\isadigit{0}}}\ \isavar{E{\isadigit{1}}{\isachardot}{\kern0pt}{\isadigit{0}}}\ \isavar{ar{\isadigit{1}}{\isachardot}{\kern0pt}{\isadigit{0}}}\ \isavar{rk{\isadigit{1}}{\isachardot}{\kern0pt}{\isadigit{0}}}\ \isavar{ante{\isadigit{1}}{\isachardot}{\kern0pt}{\isadigit{0}}}{\isacharsemicolon}{\kern0pt}\ \isaconst{sri{\isacharunderscore}{\kern0pt}tab}\ \isavar{slt{\isadigit{2}}{\isachardot}{\kern0pt}{\isadigit{0}}}\ \isavar{sR{\isadigit{2}}{\isachardot}{\kern0pt}{\isadigit{0}}}\ \isavar{E{\isadigit{2}}{\isachardot}{\kern0pt}{\isadigit{0}}}\ \isavar{ar{\isadigit{2}}{\isachardot}{\kern0pt}{\isadigit{0}}}\ \isavar{rk{\isadigit{2}}{\isachardot}{\kern0pt}{\isadigit{0}}}\ \isavar{ante{\isadigit{2}}{\isachardot}{\kern0pt}{\isadigit{0}}}{\isacharsemicolon}{\kern0pt}\ \isavar{E{\isadigit{1}}{\isachardot}{\kern0pt}{\isadigit{0}}}\ {\isasyminter}\ \isavar{E{\isadigit{2}}{\isachardot}{\kern0pt}{\isadigit{0}}}\ {\isacharequal}{\kern0pt}\ {\isacharbraceleft}{\kern0pt}{\isacharbraceright}{\kern0pt}{\isacharsemicolon}{\kern0pt}\ \isavar{rk{\isadigit{1}}{\isachardot}{\kern0pt}{\isadigit{0}}}\ {\isacharbackquote}{\kern0pt}\ \isavar{E{\isadigit{1}}{\isachardot}{\kern0pt}{\isadigit{0}}}\ {\isasyminter}\ \isavar{rk{\isadigit{2}}{\isachardot}{\kern0pt}{\isadigit{0}}}\ {\isacharbackquote}{\kern0pt}\ \isavar{E{\isadigit{2}}{\isachardot}{\kern0pt}{\isadigit{0}}}\ {\isacharequal}{\kern0pt}\ {\isacharbraceleft}{\kern0pt}{\isacharbraceright}{\kern0pt}{\isasymrbrakk}\ {\isasymLongrightarrow}\ \isaconst{sri{\isacharunderscore}{\kern0pt}tab}\ {\isacharparenleft}{\kern0pt}\isaconst{sri{\isacharunderscore}{\kern0pt}mix}\ {\isacharparenleft}{\kern0pt}{\isasymlambda}\isabound{r}{\isachardot}{\kern0pt}\ \isabound{r}\ {\isasymin}\ \isavar{rk{\isadigit{2}}{\isachardot}{\kern0pt}{\isadigit{0}}}\ {\isacharbackquote}{\kern0pt}\ \isavar{E{\isadigit{2}}{\isachardot}{\kern0pt}{\isadigit{0}}}{\isacharparenright}{\kern0pt}\ \isavar{slt{\isadigit{2}}{\isachardot}{\kern0pt}{\isadigit{0}}}\ \isavar{slt{\isadigit{1}}{\isachardot}{\kern0pt}{\isadigit{0}}}{\isacharparenright}{\kern0pt}\ {\isacharparenleft}{\kern0pt}\isaconst{sri{\isacharunderscore}{\kern0pt}mix}\ {\isacharparenleft}{\kern0pt}{\isasymlambda}\isabound{r}{\isachardot}{\kern0pt}\ \isabound{r}\ {\isasymin}\ \isavar{rk{\isadigit{2}}{\isachardot}{\kern0pt}{\isadigit{0}}}\ {\isacharbackquote}{\kern0pt}\ \isavar{E{\isadigit{2}}{\isachardot}{\kern0pt}{\isadigit{0}}}{\isacharparenright}{\kern0pt}\ \isavar{sR{\isadigit{2}}{\isachardot}{\kern0pt}{\isadigit{0}}}\ \isavar{sR{\isadigit{1}}{\isachardot}{\kern0pt}{\isadigit{0}}}{\isacharparenright}{\kern0pt}\ {\isacharparenleft}{\kern0pt}\isavar{E{\isadigit{1}}{\isachardot}{\kern0pt}{\isadigit{0}}}\ {\isasymunion}\ \isavar{E{\isadigit{2}}{\isachardot}{\kern0pt}{\isadigit{0}}}{\isacharparenright}{\kern0pt}\ {\isacharparenleft}{\kern0pt}\isaconst{sri{\isacharunderscore}{\kern0pt}un}\ \isavar{E{\isadigit{2}}{\isachardot}{\kern0pt}{\isadigit{0}}}\ \isavar{ar{\isadigit{1}}{\isachardot}{\kern0pt}{\isadigit{0}}}\ \isavar{ar{\isadigit{2}}{\isachardot}{\kern0pt}{\isadigit{0}}}{\isacharparenright}{\kern0pt}\ {\isacharparenleft}{\kern0pt}\isaconst{sri{\isacharunderscore}{\kern0pt}un}\ \isavar{E{\isadigit{2}}{\isachardot}{\kern0pt}{\isadigit{0}}}\ \isavar{rk{\isadigit{1}}{\isachardot}{\kern0pt}{\isadigit{0}}}\ \isavar{rk{\isadigit{2}}{\isachardot}{\kern0pt}{\isadigit{0}}}{\isacharparenright}{\kern0pt}\ {\isacharparenleft}{\kern0pt}\isaconst{sri{\isacharunderscore}{\kern0pt}un}\ \isavar{E{\isadigit{2}}{\isachardot}{\kern0pt}{\isadigit{0}}}\ \isavar{ante{\isadigit{1}}{\isachardot}{\kern0pt}{\isadigit{0}}}\ \isavar{ante{\isadigit{2}}{\isachardot}{\kern0pt}{\isadigit{0}}}{\isacharparenright}{\kern0pt}}%
}%
\SNIP{Hybrids-Paper-Statements:thm:sri-un-incl1-mix-0}{%
\isakeywordONE{thm}\isamarkupfalse%
\ sri{\isacharunderscore}{\kern0pt}un{\isacharunderscore}{\kern0pt}incl{\isadigit{1}}{\isacharunderscore}{\kern0pt}mix%
\isanewline%
}%
\SNIP{Hybrids-Paper-Statements:thm:sri-un-incl1-mix-1}{%
\isa{{\isasymlbrakk}\isaconst{sri{\isacharunderscore}{\kern0pt}tab}\ \isavar{slt{\isadigit{1}}{\isachardot}{\kern0pt}{\isadigit{0}}}\ \isavar{sR{\isadigit{1}}{\isachardot}{\kern0pt}{\isadigit{0}}}\ \isavar{E{\isadigit{1}}{\isachardot}{\kern0pt}{\isadigit{0}}}\ \isavar{ar{\isadigit{1}}{\isachardot}{\kern0pt}{\isadigit{0}}}\ \isavar{rk{\isadigit{1}}{\isachardot}{\kern0pt}{\isadigit{0}}}\ \isavar{ante{\isadigit{1}}{\isachardot}{\kern0pt}{\isadigit{0}}}{\isacharsemicolon}{\kern0pt}\ \isaconst{sri{\isacharunderscore}{\kern0pt}tab}\ \isavar{slt{\isadigit{2}}{\isachardot}{\kern0pt}{\isadigit{0}}}\ \isavar{sR{\isadigit{2}}{\isachardot}{\kern0pt}{\isadigit{0}}}\ \isavar{E{\isadigit{2}}{\isachardot}{\kern0pt}{\isadigit{0}}}\ \isavar{ar{\isadigit{2}}{\isachardot}{\kern0pt}{\isadigit{0}}}\ \isavar{rk{\isadigit{2}}{\isachardot}{\kern0pt}{\isadigit{0}}}\ \isavar{ante{\isadigit{2}}{\isachardot}{\kern0pt}{\isadigit{0}}}{\isacharsemicolon}{\kern0pt}\ \isavar{E{\isadigit{1}}{\isachardot}{\kern0pt}{\isadigit{0}}}\ {\isasyminter}\ \isavar{E{\isadigit{2}}{\isachardot}{\kern0pt}{\isadigit{0}}}\ {\isacharequal}{\kern0pt}\ {\isacharbraceleft}{\kern0pt}{\isacharbraceright}{\kern0pt}{\isacharsemicolon}{\kern0pt}\ \isavar{rk{\isadigit{1}}{\isachardot}{\kern0pt}{\isadigit{0}}}\ {\isacharbackquote}{\kern0pt}\ \isavar{E{\isadigit{1}}{\isachardot}{\kern0pt}{\isadigit{0}}}\ {\isasyminter}\ \isavar{rk{\isadigit{2}}{\isachardot}{\kern0pt}{\isadigit{0}}}\ {\isacharbackquote}{\kern0pt}\ \isavar{E{\isadigit{2}}{\isachardot}{\kern0pt}{\isadigit{0}}}\ {\isacharequal}{\kern0pt}\ {\isacharbraceleft}{\kern0pt}{\isacharbraceright}{\kern0pt}{\isasymrbrakk}\ {\isasymLongrightarrow}\ \isaconst{sri{\isacharunderscore}{\kern0pt}incl}\ {\isacharparenleft}{\kern0pt}\isaconst{sri{\isacharunderscore}{\kern0pt}mix}\ {\isacharparenleft}{\kern0pt}{\isasymlambda}\isabound{r}{\isachardot}{\kern0pt}\ \isabound{r}\ {\isasymin}\ \isavar{rk{\isadigit{2}}{\isachardot}{\kern0pt}{\isadigit{0}}}\ {\isacharbackquote}{\kern0pt}\ \isavar{E{\isadigit{2}}{\isachardot}{\kern0pt}{\isadigit{0}}}{\isacharparenright}{\kern0pt}\ \isavar{slt{\isadigit{2}}{\isachardot}{\kern0pt}{\isadigit{0}}}\ \isavar{slt{\isadigit{1}}{\isachardot}{\kern0pt}{\isadigit{0}}}{\isacharparenright}{\kern0pt}\ {\isacharparenleft}{\kern0pt}\isaconst{sri{\isacharunderscore}{\kern0pt}mix}\ {\isacharparenleft}{\kern0pt}{\isasymlambda}\isabound{r}{\isachardot}{\kern0pt}\ \isabound{r}\ {\isasymin}\ \isavar{rk{\isadigit{2}}{\isachardot}{\kern0pt}{\isadigit{0}}}\ {\isacharbackquote}{\kern0pt}\ \isavar{E{\isadigit{2}}{\isachardot}{\kern0pt}{\isadigit{0}}}{\isacharparenright}{\kern0pt}\ \isavar{sR{\isadigit{2}}{\isachardot}{\kern0pt}{\isadigit{0}}}\ \isavar{sR{\isadigit{1}}{\isachardot}{\kern0pt}{\isadigit{0}}}{\isacharparenright}{\kern0pt}\ \isavar{E{\isadigit{1}}{\isachardot}{\kern0pt}{\isadigit{0}}}\ \isavar{ar{\isadigit{1}}{\isachardot}{\kern0pt}{\isadigit{0}}}\ \isavar{rk{\isadigit{1}}{\isachardot}{\kern0pt}{\isadigit{0}}}\ \isavar{ante{\isadigit{1}}{\isachardot}{\kern0pt}{\isadigit{0}}}\ {\isacharparenleft}{\kern0pt}\isavar{E{\isadigit{1}}{\isachardot}{\kern0pt}{\isadigit{0}}}\ {\isasymunion}\ \isavar{E{\isadigit{2}}{\isachardot}{\kern0pt}{\isadigit{0}}}{\isacharparenright}{\kern0pt}\ {\isacharparenleft}{\kern0pt}\isaconst{sri{\isacharunderscore}{\kern0pt}un}\ \isavar{E{\isadigit{2}}{\isachardot}{\kern0pt}{\isadigit{0}}}\ \isavar{ar{\isadigit{1}}{\isachardot}{\kern0pt}{\isadigit{0}}}\ \isavar{ar{\isadigit{2}}{\isachardot}{\kern0pt}{\isadigit{0}}}{\isacharparenright}{\kern0pt}\ {\isacharparenleft}{\kern0pt}\isaconst{sri{\isacharunderscore}{\kern0pt}un}\ \isavar{E{\isadigit{2}}{\isachardot}{\kern0pt}{\isadigit{0}}}\ \isavar{rk{\isadigit{1}}{\isachardot}{\kern0pt}{\isadigit{0}}}\ \isavar{rk{\isadigit{2}}{\isachardot}{\kern0pt}{\isadigit{0}}}{\isacharparenright}{\kern0pt}\ {\isacharparenleft}{\kern0pt}\isaconst{sri{\isacharunderscore}{\kern0pt}un}\ \isavar{E{\isadigit{2}}{\isachardot}{\kern0pt}{\isadigit{0}}}\ \isavar{ante{\isadigit{1}}{\isachardot}{\kern0pt}{\isadigit{0}}}\ \isavar{ante{\isadigit{2}}{\isachardot}{\kern0pt}{\isadigit{0}}}{\isacharparenright}{\kern0pt}}%
}%
\SNIP{Hybrids-Paper-Statements:thm:sri-un-incl2-mix-0}{%
\isakeywordONE{thm}\isamarkupfalse%
\ sri{\isacharunderscore}{\kern0pt}un{\isacharunderscore}{\kern0pt}incl{\isadigit{2}}{\isacharunderscore}{\kern0pt}mix%
\isanewline%
}%
\SNIP{Hybrids-Paper-Statements:thm:sri-un-incl2-mix-1}{%
\isa{{\isasymlbrakk}\isaconst{sri{\isacharunderscore}{\kern0pt}tab}\ \isavar{slt{\isadigit{1}}{\isachardot}{\kern0pt}{\isadigit{0}}}\ \isavar{sR{\isadigit{1}}{\isachardot}{\kern0pt}{\isadigit{0}}}\ \isavar{E{\isadigit{1}}{\isachardot}{\kern0pt}{\isadigit{0}}}\ \isavar{ar{\isadigit{1}}{\isachardot}{\kern0pt}{\isadigit{0}}}\ \isavar{rk{\isadigit{1}}{\isachardot}{\kern0pt}{\isadigit{0}}}\ \isavar{ante{\isadigit{1}}{\isachardot}{\kern0pt}{\isadigit{0}}}{\isacharsemicolon}{\kern0pt}\ \isaconst{sri{\isacharunderscore}{\kern0pt}tab}\ \isavar{slt{\isadigit{2}}{\isachardot}{\kern0pt}{\isadigit{0}}}\ \isavar{sR{\isadigit{2}}{\isachardot}{\kern0pt}{\isadigit{0}}}\ \isavar{E{\isadigit{2}}{\isachardot}{\kern0pt}{\isadigit{0}}}\ \isavar{ar{\isadigit{2}}{\isachardot}{\kern0pt}{\isadigit{0}}}\ \isavar{rk{\isadigit{2}}{\isachardot}{\kern0pt}{\isadigit{0}}}\ \isavar{ante{\isadigit{2}}{\isachardot}{\kern0pt}{\isadigit{0}}}{\isacharsemicolon}{\kern0pt}\ \isavar{E{\isadigit{1}}{\isachardot}{\kern0pt}{\isadigit{0}}}\ {\isasyminter}\ \isavar{E{\isadigit{2}}{\isachardot}{\kern0pt}{\isadigit{0}}}\ {\isacharequal}{\kern0pt}\ {\isacharbraceleft}{\kern0pt}{\isacharbraceright}{\kern0pt}{\isacharsemicolon}{\kern0pt}\ \isavar{rk{\isadigit{1}}{\isachardot}{\kern0pt}{\isadigit{0}}}\ {\isacharbackquote}{\kern0pt}\ \isavar{E{\isadigit{1}}{\isachardot}{\kern0pt}{\isadigit{0}}}\ {\isasyminter}\ \isavar{rk{\isadigit{2}}{\isachardot}{\kern0pt}{\isadigit{0}}}\ {\isacharbackquote}{\kern0pt}\ \isavar{E{\isadigit{2}}{\isachardot}{\kern0pt}{\isadigit{0}}}\ {\isacharequal}{\kern0pt}\ {\isacharbraceleft}{\kern0pt}{\isacharbraceright}{\kern0pt}{\isasymrbrakk}\ {\isasymLongrightarrow}\ \isaconst{sri{\isacharunderscore}{\kern0pt}incl}\ {\isacharparenleft}{\kern0pt}\isaconst{sri{\isacharunderscore}{\kern0pt}mix}\ {\isacharparenleft}{\kern0pt}{\isasymlambda}\isabound{r}{\isachardot}{\kern0pt}\ \isabound{r}\ {\isasymin}\ \isavar{rk{\isadigit{2}}{\isachardot}{\kern0pt}{\isadigit{0}}}\ {\isacharbackquote}{\kern0pt}\ \isavar{E{\isadigit{2}}{\isachardot}{\kern0pt}{\isadigit{0}}}{\isacharparenright}{\kern0pt}\ \isavar{slt{\isadigit{2}}{\isachardot}{\kern0pt}{\isadigit{0}}}\ \isavar{slt{\isadigit{1}}{\isachardot}{\kern0pt}{\isadigit{0}}}{\isacharparenright}{\kern0pt}\ {\isacharparenleft}{\kern0pt}\isaconst{sri{\isacharunderscore}{\kern0pt}mix}\ {\isacharparenleft}{\kern0pt}{\isasymlambda}\isabound{r}{\isachardot}{\kern0pt}\ \isabound{r}\ {\isasymin}\ \isavar{rk{\isadigit{2}}{\isachardot}{\kern0pt}{\isadigit{0}}}\ {\isacharbackquote}{\kern0pt}\ \isavar{E{\isadigit{2}}{\isachardot}{\kern0pt}{\isadigit{0}}}{\isacharparenright}{\kern0pt}\ \isavar{sR{\isadigit{2}}{\isachardot}{\kern0pt}{\isadigit{0}}}\ \isavar{sR{\isadigit{1}}{\isachardot}{\kern0pt}{\isadigit{0}}}{\isacharparenright}{\kern0pt}\ \isavar{E{\isadigit{2}}{\isachardot}{\kern0pt}{\isadigit{0}}}\ \isavar{ar{\isadigit{2}}{\isachardot}{\kern0pt}{\isadigit{0}}}\ \isavar{rk{\isadigit{2}}{\isachardot}{\kern0pt}{\isadigit{0}}}\ \isavar{ante{\isadigit{2}}{\isachardot}{\kern0pt}{\isadigit{0}}}\ {\isacharparenleft}{\kern0pt}\isavar{E{\isadigit{1}}{\isachardot}{\kern0pt}{\isadigit{0}}}\ {\isasymunion}\ \isavar{E{\isadigit{2}}{\isachardot}{\kern0pt}{\isadigit{0}}}{\isacharparenright}{\kern0pt}\ {\isacharparenleft}{\kern0pt}\isaconst{sri{\isacharunderscore}{\kern0pt}un}\ \isavar{E{\isadigit{2}}{\isachardot}{\kern0pt}{\isadigit{0}}}\ \isavar{ar{\isadigit{1}}{\isachardot}{\kern0pt}{\isadigit{0}}}\ \isavar{ar{\isadigit{2}}{\isachardot}{\kern0pt}{\isadigit{0}}}{\isacharparenright}{\kern0pt}\ {\isacharparenleft}{\kern0pt}\isaconst{sri{\isacharunderscore}{\kern0pt}un}\ \isavar{E{\isadigit{2}}{\isachardot}{\kern0pt}{\isadigit{0}}}\ \isavar{rk{\isadigit{1}}{\isachardot}{\kern0pt}{\isadigit{0}}}\ \isavar{rk{\isadigit{2}}{\isachardot}{\kern0pt}{\isadigit{0}}}{\isacharparenright}{\kern0pt}\ {\isacharparenleft}{\kern0pt}\isaconst{sri{\isacharunderscore}{\kern0pt}un}\ \isavar{E{\isadigit{2}}{\isachardot}{\kern0pt}{\isadigit{0}}}\ \isavar{ante{\isadigit{1}}{\isachardot}{\kern0pt}{\isadigit{0}}}\ \isavar{ante{\isadigit{2}}{\isachardot}{\kern0pt}{\isadigit{0}}}{\isacharparenright}{\kern0pt}}%
}%
\SNIP{Hybrids-Paper-Statements:thm:sri-hostvI-0}{%
\isakeywordONE{thm}\isamarkupfalse%
\ sri{\isacharunderscore}{\kern0pt}hostvI%
\isanewline%
}%
\SNIP{Hybrids-Paper-Statements:thm:sri-hostvI-1}{%
\isa{{\isasymlbrakk}\isaconst{sri{\isacharunderscore}{\kern0pt}host}\ \isavar{slt}\ \isavar{sR}\ \isavar{E}\ \isavar{ar}\ \isavar{lv}\ \isavar{ante}\ \isavar{X}{\isacharsemicolon}{\kern0pt}\ \isaconst{sri{\isacharunderscore}{\kern0pt}ordv}\ \isavar{slt}\ \isavar{sR}{\isasymrbrakk}\ {\isasymLongrightarrow}\ \isaconst{sri{\isacharunderscore}{\kern0pt}hostv}\ \isavar{slt}\ \isavar{sR}\ \isavar{E}\ \isavar{ar}\ \isavar{lv}\ \isavar{ante}\ \isavar{X}}%
}%
\SNIP{Hybrids-Paper-Statements:thm:sri-bad-not-tab-sound-0}{%
\isakeywordONE{thm}\isamarkupfalse%
\ sri{\isacharunderscore}{\kern0pt}bad{\isacharunderscore}{\kern0pt}not{\isacharunderscore}{\kern0pt}tab{\isacharunderscore}{\kern0pt}sound%
\isanewline%
}%
\SNIP{Hybrids-Paper-Statements:thm:sri-bad-not-tab-sound-1}{%
\isa{\isaconst{sri{\isacharunderscore}{\kern0pt}ordv}\ \isavar{slt}\ \isavar{sR}\ {\isasymLongrightarrow}\ {\isasymnot}\ \isaconst{sri{\isacharunderscore}{\kern0pt}tab}\ \isavar{slt}\ \isavar{sR}\ {\isacharbraceleft}{\kern0pt}{\isadigit{1}}{\isadigit{0}}{\isacharbraceright}{\kern0pt}\ {\isacharparenleft}{\kern0pt}{\isasymlambda}{\isacharunderscore}{\kern0pt}{\isachardot}{\kern0pt}\ {\isadigit{1}}{\isacharparenright}{\kern0pt}\ \isavar{lv}\ \isaconst{sri{\isacharunderscore}{\kern0pt}bad{\isacharunderscore}{\kern0pt}ante}}%
}%
\SNIP{Hybrids-Paper-Statements:thm:rku-tab-rev-0}{%
\isakeywordONE{thm}\isamarkupfalse%
\ rku{\isacharunderscore}{\kern0pt}tab{\isacharunderscore}{\kern0pt}rev%
\isanewline%
}%
\SNIP{Hybrids-Paper-Statements:thm:rku-tab-rev-1}{%
\isa{\isaconst{sri{\isacharunderscore}{\kern0pt}tab{\isacharunderscore}{\kern0pt}rev}\ \isaconst{sri{\isacharunderscore}{\kern0pt}nlt}\ \isaconst{sri{\isacharunderscore}{\kern0pt}nR}\ \isaconst{rku{\isacharunderscore}{\kern0pt}E}\ \isaconst{rku{\isacharunderscore}{\kern0pt}ar}\ \isaconst{rku{\isacharunderscore}{\kern0pt}lv}\ \isaconst{rku{\isacharunderscore}{\kern0pt}ante}\ {\isacharparenleft}{\kern0pt}{\isasymlambda}\isabound{x}\ \isabound{y}{\isachardot}{\kern0pt}\ \isaconst{rku{\isacharunderscore}{\kern0pt}ar}\ \isabound{x}{\isacharparenright}{\kern0pt}\ {\isacharparenleft}{\kern0pt}{\isasymlambda}\isabound{x}\ \isabound{y}{\isachardot}{\kern0pt}\ {\isasymlbrace}\isaconst{rku{\isacharunderscore}{\kern0pt}ante}\ \isabound{x}\ {\isacharparenleft}{\kern0pt}\isaconst{decode}\ \isabound{y}{\isacharparenright}{\kern0pt}{\isasymrbrace}{\isacharparenright}{\kern0pt}}%
}%
\SNIP{Hybrids-Paper-Statements:thm:grk-tab-rev-0}{%
\isakeywordONE{thm}\isamarkupfalse%
\ grk{\isacharunderscore}{\kern0pt}tab{\isacharunderscore}{\kern0pt}rev%
\isanewline%
}%
\SNIP{Hybrids-Paper-Statements:thm:grk-tab-rev-1}{%
\isa{\isaconst{sri{\isacharunderscore}{\kern0pt}tab{\isacharunderscore}{\kern0pt}rev}\ \isaconst{sri{\isacharunderscore}{\kern0pt}nlt}\ \isaconst{sri{\isacharunderscore}{\kern0pt}nR}\ \isaconst{grk{\isacharunderscore}{\kern0pt}E}\ \isaconst{grk{\isacharunderscore}{\kern0pt}ar}\ \isaconst{grk{\isacharunderscore}{\kern0pt}lv}\ \isaconst{grk{\isacharunderscore}{\kern0pt}ante}\ \isaconst{grk{\isacharunderscore}{\kern0pt}arC}\ \isaconst{grk{\isacharunderscore}{\kern0pt}anteC}}%
}%
\SNIP{Hybrids-Paper-Statements:context:sri-sound-0}{%
\isakeywordONE{context}\isamarkupfalse%
\ sri{\isacharunderscore}{\kern0pt}sound%
}%
\SNIP{Hybrids-Paper-Statements:thm:sri-prf-sound-0}{%
\isakeywordONE{thm}\isamarkupfalse%
\ sri{\isacharunderscore}{\kern0pt}prf{\isacharunderscore}{\kern0pt}sound%
\isanewline%
}%
\SNIP{Hybrids-Paper-Statements:thm:sri-prf-sound-1}{%
\isa{{\isasymlbrakk}\isaconst{kS{\isachardot}{\kern0pt}valid}\ \isavar{P}{\isacharsemicolon}{\kern0pt}\ \isavar{P}\ {\isasymC}{\isasymlbrakk}\isavar{H}\ {\isasymturnstile}\ \isavar{c}{\isasymrbrakk}{\isacharsemicolon}{\kern0pt}\ \isaconst{wfcW}\ {\isacharparenleft}{\kern0pt}\isaconst{wftx}\ \isafree{E}{\isacharparenright}{\kern0pt}\ \isavar{H}{\isasymrbrakk}\ {\isasymLongrightarrow}\ \isaconst{sri{\isacharunderscore}{\kern0pt}owsjt}\ \isavar{H}\ \isavar{c}}%
}%
\SNIP{Hybrids-Paper-Statements:thm:sri-true-iff-0}{%
\isakeywordONE{thm}\isamarkupfalse%
\ sri{\isacharunderscore}{\kern0pt}true{\isacharunderscore}{\kern0pt}iff%
\isanewline%
}%
\SNIP{Hybrids-Paper-Statements:thm:sri-true-iff-1}{%
\isa{\isaconst{wftx}\ \isafree{E}\ \isavar{c}\ {\isasymLongrightarrow}\ {\isacharparenleft}{\kern0pt}{\isasymemptyset}\ {\isasymturnstile}\ \isavar{c}{\isacharparenright}{\kern0pt}\ {\isacharequal}{\kern0pt}\ {\isacharparenleft}{\kern0pt}{\isasymexists}\isabound{s}{\isachardot}{\kern0pt}\ \isaconst{rkT}\ \isabound{s}\ \isavar{c}\ {\isasymlbrace}\isaconst{True}{\isasymrbrace}{\isacharparenright}{\kern0pt}}%
}%
\SNIP{Hybrids-Paper-Statements:thm:sri-consistent-0}{%
\isakeywordONE{thm}\isamarkupfalse%
\ sri{\isacharunderscore}{\kern0pt}consistent%
\isanewline%
}%
\SNIP{Hybrids-Paper-Statements:thm:sri-consistent-1}{%
\isa{{\isasymnot}\ {\isasymemptyset}\ {\isasymturnstile}\ \isactrlbold {\isadigit{0}}\ \isactrlbold {\isacharequal}{\kern0pt}\ \isactrlbold n{\isadigit{1}}}%
}%
\SNIP{Hybrids-Paper-Statements:thm:sri-no-contra-0}{%
\isakeywordONE{thm}\isamarkupfalse%
\ sri{\isacharunderscore}{\kern0pt}no{\isacharunderscore}{\kern0pt}contra%
\isanewline%
}%
\SNIP{Hybrids-Paper-Statements:thm:sri-no-contra-1}{%
\isa{{\isasymlbrakk}{\isasymemptyset}\ {\isasymturnstile}\ \isavar{c}{\isacharsemicolon}{\kern0pt}\ {\isasymemptyset}\ {\isasymturnstile}\ \isactrlbold {\isasymnot}\isavar{c}{\isasymrbrakk}\ {\isasymLongrightarrow}\ \isaconst{False}}%
}%
\SNIP{Hybrids-Paper-Statements:thm:sri-disj-prop-0}{%
\isakeywordONE{thm}\isamarkupfalse%
\ sri{\isacharunderscore}{\kern0pt}disj{\isacharunderscore}{\kern0pt}prop%
\isanewline%
}%
\SNIP{Hybrids-Paper-Statements:thm:sri-disj-prop-1}{%
\isa{{\isasymemptyset}\ {\isasymturnstile}\ \isavar{a}\ \isactrlbold {\isasymor}\ \isavar{b}\ {\isasymLongrightarrow}\ {\isasymemptyset}\ {\isasymturnstile}\ \isavar{a}\ {\isasymor}\ {\isasymemptyset}\ {\isasymturnstile}\ \isavar{b}}%
}%
\SNIP{Hybrids-Paper-Statements:thm:sri-not-all-witness-0}{%
\isakeywordONE{thm}\isamarkupfalse%
\ sri{\isacharunderscore}{\kern0pt}not{\isacharunderscore}{\kern0pt}all{\isacharunderscore}{\kern0pt}witness%
\isanewline%
}%
\SNIP{Hybrids-Paper-Statements:thm:sri-not-all-witness-1}{%
\isa{{\isasymemptyset}\ {\isasymturnstile}\ \isactrlbold {\isasymnot}\isactrlbold A\ \isactrlbold {\isasymcdot}\ \isavar{u}\ {\isasymLongrightarrow}\ {\isasymexists}\isabound{n}{\isachardot}{\kern0pt}\ {\isasymemptyset}\ {\isasymturnstile}\ \isactrlbold {\isasymnot}\isavar{u}\ \isactrlbold {\isasymcdot}\ {\isacharparenleft}{\kern0pt}\isactrlbold n\isabound{n}{\isacharparenright}{\kern0pt}}%
}%
\SNIP{Hybrids-Paper-Statements:thm:sri-ri-iff-0}{%
\isakeywordONE{thm}\isamarkupfalse%
\ sri{\isacharunderscore}{\kern0pt}ri{\isacharunderscore}{\kern0pt}iff%
\isanewline%
}%
\SNIP{Hybrids-Paper-Statements:thm:sri-ri-iff-1}{%
\isa{{\isasymlbrakk}\isavar{k}\ {\isasymin}\ \isafree{E}{\isacharsemicolon}{\kern0pt}\ \isaconst{length}\ \isavar{ns}\ {\isacharequal}{\kern0pt}\ \isafree{ar}\ \isavar{k}{\isasymrbrakk}\ {\isasymLongrightarrow}\ {\isacharparenleft}{\kern0pt}{\isasymemptyset}\ {\isasymturnstile}\ \isaconst{sri{\isacharunderscore}{\kern0pt}F}\ \isavar{k}\ {\isacharparenleft}{\kern0pt}\isaconst{map}\ \isaconst{trm{\isacharunderscore}{\kern0pt}num}\ \isavar{ns}{\isacharparenright}{\kern0pt}\ \isavar{b}{\isacharparenright}{\kern0pt}\ {\isacharequal}{\kern0pt}\ {\isacharparenleft}{\kern0pt}{\isacharbraceleft}{\kern0pt}{\isacharbar}{\kern0pt}\isafree{ante}\ \isavar{k}\ {\isacharparenleft}{\kern0pt}\isaconst{map}\ \isaconst{trm{\isacharunderscore}{\kern0pt}num}\ \isavar{ns}{\isacharparenright}{\kern0pt}{\isacharbar}{\kern0pt}{\isacharbraceright}{\kern0pt}\ {\isasymturnstile}\ \isavar{b}{\isacharparenright}{\kern0pt}}%
}%
\SNIP{Hybrids-Paper-Statements:thm:sri-ri-not-refuted-0}{%
\isakeywordONE{thm}\isamarkupfalse%
\ sri{\isacharunderscore}{\kern0pt}ri{\isacharunderscore}{\kern0pt}not{\isacharunderscore}{\kern0pt}refuted%
\isanewline%
}%
\SNIP{Hybrids-Paper-Statements:thm:sri-ri-not-refuted-1}{%
\isa{\isavar{k}\ {\isasymin}\ \isafree{E}\ {\isasymLongrightarrow}\ {\isasymnot}\ {\isasymemptyset}\ {\isasymturnstile}\ \isactrlbold {\isasymnot}\isaconst{sri{\isacharunderscore}{\kern0pt}F}\ \isavar{k}\ \isavar{ts}\ \isavar{b}}%
}%
\SNIP{Hybrids-Paper-Statements:thm:sri-pg-0}{%
\isakeywordONE{thm}\isamarkupfalse%
\ sri{\isacharunderscore}{\kern0pt}pg%
\isanewline%
}%
\SNIP{Hybrids-Paper-Statements:thm:sri-pg-1}{%
\isa{\isaconst{sri{\isacharunderscore}{\kern0pt}cert{\isacharunderscore}{\kern0pt}iface}\ {\isacharparenleft}{\kern0pt}{\isasymturnstile}{\isacharparenright}{\kern0pt}\ {\isacharparenleft}{\kern0pt}{\isacharparenleft}{\kern0pt}{\isasymturnstile}{\isacharparenright}{\kern0pt}\ {\isasymemptyset}{\isacharparenright}{\kern0pt}\ {\isacharparenleft}{\kern0pt}{\isasymlambda}\isabound{c}{\isachardot}{\kern0pt}\ {\isasymemptyset}\ {\isasymturnstile}\ \isactrlbold {\isasymnot}\isabound{c}{\isacharparenright}{\kern0pt}}%
}%
\SNIP{Hybrids-Paper-Statements:thm:sri-base-gsem-sound-0}{%
\isakeywordONE{thm}\isamarkupfalse%
\ sri{\isacharunderscore}{\kern0pt}base{\isacharunderscore}{\kern0pt}gsem{\isacharunderscore}{\kern0pt}sound%
\isanewline%
}%
\SNIP{Hybrids-Paper-Statements:thm:sri-base-gsem-sound-1}{%
\isa{\isaconst{gsem{\isacharunderscore}{\kern0pt}sound}\ \isaconst{sri{\isacharunderscore}{\kern0pt}bS}\ \isaconst{sri{\isacharunderscore}{\kern0pt}bstep}}%
}%
\SNIP{Hybrids-Paper-Statements:thm:sri-cfix-not-N-0}{%
\isakeywordONE{thm}\isamarkupfalse%
\ sri{\isacharunderscore}{\kern0pt}cfix{\isacharunderscore}{\kern0pt}not{\isacharunderscore}{\kern0pt}N%
\isanewline%
}%
\SNIP{Hybrids-Paper-Statements:thm:sri-cfix-not-N-1}{%
\isa{{\isasymlbrakk}\isavar{k}\ {\isasymin}\ \isafree{E}{\isacharsemicolon}{\kern0pt}\ \isafree{ar}\ \isavar{k}\ {\isacharequal}{\kern0pt}\ {\isadigit{1}}{\isasymrbrakk}\ {\isasymLongrightarrow}\ {\isasymnot}\ {\isasymemptyset}\ {\isasymturnstile}\ \isaconst{sri{\isacharunderscore}{\kern0pt}cfix}\ \isavar{k}\ \isactrlbold N}%
}%
\SNIP{Hybrids-Paper-Statements:thm:rkr-diagK-iff-0}{%
\isakeywordONE{thm}\isamarkupfalse%
\ rkr{\isacharunderscore}{\kern0pt}diagK{\isacharunderscore}{\kern0pt}iff%
\isanewline%
}%
\SNIP{Hybrids-Paper-Statements:thm:rkr-diagK-iff-1}{%
\isa{{\isacharparenleft}{\kern0pt}\isavar{x}\ {\isasymin}\ \isaconst{diagK}{\isacharparenright}{\kern0pt}\ {\isacharequal}{\kern0pt}\ {\isacharparenleft}{\kern0pt}{\isasymemptyset}\ {\isasymturnstile}\ \isactrlbold {\isasymnot}\isaconst{ouniv}\ \isavar{x}{\isacharparenright}{\kern0pt}}%
}%
\SNIP{Hybrids-Paper-Statements:thm:rkr-not-recs-0}{%
\isakeywordONE{thm}\isamarkupfalse%
\ rkr{\isacharunderscore}{\kern0pt}not{\isacharunderscore}{\kern0pt}recs%
\isanewline%
}%
\SNIP{Hybrids-Paper-Statements:thm:rkr-not-recs-1}{%
\isa{{\isasymnot}\ \isaconst{recs}\ {\isacharbraceleft}{\kern0pt}\isabound{k}{\isachardot}{\kern0pt}\ {\isasymemptyset}\ {\isasymturnstile}\ \isaconst{decode}\ \isabound{k}{\isacharbraceright}{\kern0pt}}%
}%
\SNIP{Hybrids-Paper-Statements:thm:rkr-rosser-not-recs-0}{%
\isakeywordONE{thm}\isamarkupfalse%
\ rkr{\isacharunderscore}{\kern0pt}rosser{\isacharunderscore}{\kern0pt}not{\isacharunderscore}{\kern0pt}recs%
\isanewline%
}%
\SNIP{Hybrids-Paper-Statements:thm:rkr-rosser-not-recs-1}{%
\isa{{\isasymnot}\ \isaconst{recs}\ {\isacharbraceleft}{\kern0pt}{\isasymlbrace}\isabound{c}{\isasymrbrace}\ {\isacharbar}{\kern0pt}\isabound{c}{\isachardot}{\kern0pt}\ {\isasymemptyset}\ {\isasymturnstile}\ \isabound{c}{\isacharbraceright}{\kern0pt}}%
}%
\SNIP{Hybrids-Paper-Statements:context:rga-syntax+1-0}{%
\isakeywordONE{context}\isamarkupfalse%
\ rga{\isacharunderscore}{\kern0pt}syntax%
}%
\SNIP{Hybrids-Paper-Statements:thm:sri-cert-iface-def-0}{%
\isakeywordONE{thm}\isamarkupfalse%
\ sri{\isacharunderscore}{\kern0pt}cert{\isacharunderscore}{\kern0pt}iface{\isacharunderscore}{\kern0pt}def%
\isanewline%
}%
\SNIP{Hybrids-Paper-Statements:thm:sri-cert-iface-def-1}{%
\isa{\isaconst{sri{\isacharunderscore}{\kern0pt}cert{\isacharunderscore}{\kern0pt}iface}\ \isavar{E}\ \isavar{Tr}\ \isavar{Fa}\ {\isacharequal}{\kern0pt}\ {\isacharparenleft}{\kern0pt}{\isacharparenleft}{\kern0pt}{\isasymforall}\isabound{w}{\isachardot}{\kern0pt}\ \isavar{Tr}\ {\isacharparenleft}{\kern0pt}\isactrlbold A\ \isactrlbold {\isasymcdot}\ \isabound{w}{\isacharparenright}{\kern0pt}\ {\isasymlongrightarrow}\ \isavar{E}\ {\isacharbraceleft}{\kern0pt}{\isacharbar}{\kern0pt}\isactrlbold v\isactrlsub {\isadigit{0}}\ \isactrlbold N{\isacharbar}{\kern0pt}{\isacharbraceright}{\kern0pt}\ {\isacharparenleft}{\kern0pt}{\isacharparenleft}{\kern0pt}{\isasymupharpoonleft}\isabound{w}{\isacharparenright}{\kern0pt}\ \isactrlbold {\isasymcdot}\ \isactrlbold v\isactrlsub {\isadigit{0}}{\isacharparenright}{\kern0pt}{\isacharparenright}{\kern0pt}\ {\isasymand}\ {\isacharparenleft}{\kern0pt}{\isasymforall}\isabound{w}{\isachardot}{\kern0pt}\ \isavar{Fa}\ {\isacharparenleft}{\kern0pt}\isactrlbold A\ \isactrlbold {\isasymcdot}\ \isabound{w}{\isacharparenright}{\kern0pt}\ {\isasymlongrightarrow}\ {\isacharparenleft}{\kern0pt}{\isasymexists}\isabound{n}{\isachardot}{\kern0pt}\ \isavar{Fa}\ {\isacharparenleft}{\kern0pt}\isabound{w}\ \isactrlbold {\isasymcdot}\ {\isacharparenleft}{\kern0pt}\isactrlbold n\isabound{n}{\isacharparenright}{\kern0pt}{\isacharparenright}{\kern0pt}{\isacharparenright}{\kern0pt}{\isacharparenright}{\kern0pt}\ {\isasymand}\ {\isacharparenleft}{\kern0pt}{\isasymforall}\isabound{a}\ \isabound{b}{\isachardot}{\kern0pt}\ \isavar{Tr}\ {\isacharparenleft}{\kern0pt}\isabound{a}\ \isactrlbold {\isasymor}\ \isabound{b}{\isacharparenright}{\kern0pt}\ {\isasymlongrightarrow}\ \isavar{Tr}\ \isabound{a}\ {\isasymor}\ \isavar{Tr}\ \isabound{b}{\isacharparenright}{\kern0pt}\ {\isasymand}\ {\isacharparenleft}{\kern0pt}{\isasymforall}\isabound{a}{\isachardot}{\kern0pt}\ \isavar{Tr}\ {\isacharparenleft}{\kern0pt}\isactrlbold {\isasymnot}\isabound{a}{\isacharparenright}{\kern0pt}\ {\isasymlongrightarrow}\ \isavar{Fa}\ \isabound{a}{\isacharparenright}{\kern0pt}\ {\isasymand}\ {\isacharparenleft}{\kern0pt}{\isasymforall}\isabound{t}{\isachardot}{\kern0pt}\ \isavar{Fa}\ \isabound{t}\ {\isasymlongrightarrow}\ {\isasymnot}\ \isavar{Tr}\ \isabound{t}{\isacharparenright}{\kern0pt}\ {\isasymand}\ {\isacharparenleft}{\kern0pt}{\isasymforall}\isabound{c}{\isachardot}{\kern0pt}\ \isaconst{prf{\isacharunderscore}{\kern0pt}derives{\isachardot}{\kern0pt}entails}\ \isaconst{rga{\isachardot}{\kern0pt}derives}\ {\isasymemptyset}\ \isabound{c}\ {\isasymlongrightarrow}\ \isavar{Tr}\ \isabound{c}{\isacharparenright}{\kern0pt}{\isacharparenright}{\kern0pt}}%
}%
\SNIP{Hybrids-Paper-Statements:context:sri-tab-re-0}{%
\isakeywordONE{context}\isamarkupfalse%
\ sri{\isacharunderscore}{\kern0pt}tab{\isacharunderscore}{\kern0pt}re%
}%
\SNIP{Hybrids-Paper-Statements:thm:n2pr-rkr-der-0}{%
\isakeywordONE{thm}\isamarkupfalse%
\ n{\isadigit{2}}pr{\isacharunderscore}{\kern0pt}rkr{\isacharunderscore}{\kern0pt}der%
\isanewline%
}%
\SNIP{Hybrids-Paper-Statements:thm:n2pr-rkr-der-1}{%
\isa{\isaconst{n{\isadigit{2}}pr}\ {\isacharparenleft}{\kern0pt}{\isasymlambda}\isabound{x}\ \isabound{y}{\isachardot}{\kern0pt}\ {\isasymlbrace}\isaconst{try{\isacharunderscore}{\kern0pt}rule}\ \isaconst{rkr{\isacharunderscore}{\kern0pt}der}\ \isabound{x}\ \isabound{y}{\isasymrbrace}{\isacharparenright}{\kern0pt}}%
}%
\SNIP{Hybrids-Paper-Statements:thm:rkr-entails-re-0}{%
\isakeywordONE{thm}\isamarkupfalse%
\ rkr{\isacharunderscore}{\kern0pt}entails{\isacharunderscore}{\kern0pt}re%
\isanewline%
}%
\SNIP{Hybrids-Paper-Statements:thm:rkr-entails-re-1}{%
\isa{\isaconst{renp}\ {\isacharparenleft}{\kern0pt}{\isasymlambda}\isabound{z}{\isachardot}{\kern0pt}\ \isaconst{rkr{\isacharunderscore}{\kern0pt}ent}\ {\isacharparenleft}{\kern0pt}\isaconst{decode}\ {\isacharparenleft}{\kern0pt}\isaconst{cpx}\ \isabound{z}{\isacharparenright}{\kern0pt}{\isacharparenright}{\kern0pt}\ {\isacharparenleft}{\kern0pt}\isaconst{decode}\ {\isacharparenleft}{\kern0pt}\isaconst{cpy}\ \isabound{z}{\isacharparenright}{\kern0pt}{\isacharparenright}{\kern0pt}{\isacharparenright}{\kern0pt}}%
}%
\SNIP{Hybrids-Paper-Statements:context:sri-tab-rev-0}{%
\isakeywordONE{context}\isamarkupfalse%
\ sri{\isacharunderscore}{\kern0pt}tab{\isacharunderscore}{\kern0pt}rev%
}%
\SNIP{Hybrids-Paper-Statements:thm:rkr-halting-undecided-0}{%
\isakeywordONE{thm}\isamarkupfalse%
\ rkr{\isacharunderscore}{\kern0pt}halting{\isacharunderscore}{\kern0pt}undecided%
\isanewline%
}%
\SNIP{Hybrids-Paper-Statements:thm:rkr-halting-undecided-1}{%
\isa{{\isasymexists}\isabound{x}{\isachardot}{\kern0pt}\ \isabound{x}\ {\isasymin}\ {\isacharminus}{\kern0pt}\ \isaconst{diagK}\ {\isasymand}\ {\isasymnot}\ \isaconst{rkr{\isacharunderscore}{\kern0pt}ent}\ {\isasymemptyset}\ {\isacharparenleft}{\kern0pt}\isactrlbold A\ \isactrlbold {\isasymcdot}\ \isaconst{ofam}\ \isabound{x}{\isacharparenright}{\kern0pt}\ {\isasymand}\ {\isasymnot}\ \isaconst{rkr{\isacharunderscore}{\kern0pt}ent}\ {\isasymemptyset}\ {\isacharparenleft}{\kern0pt}\isactrlbold {\isasymnot}\isactrlbold A\ \isactrlbold {\isasymcdot}\ \isaconst{ofam}\ \isabound{x}{\isacharparenright}{\kern0pt}}%
}%
\SNIP{Hybrids-Paper-Statements:thm:rkr-no-biv-0}{%
\isakeywordONE{thm}\isamarkupfalse%
\ rkr{\isacharunderscore}{\kern0pt}no{\isacharunderscore}{\kern0pt}biv%
\isanewline%
}%
\SNIP{Hybrids-Paper-Statements:thm:rkr-no-biv-1}{%
\isa{{\isasymexists}\isabound{x}{\isachardot}{\kern0pt}\ \isabound{x}\ {\isasymin}\ {\isacharminus}{\kern0pt}\ \isaconst{diagK}\ {\isasymand}\ {\isasymnot}\ \isaconst{rkr{\isacharunderscore}{\kern0pt}ent}\ {\isasymemptyset}\ {\isacharparenleft}{\kern0pt}\isactrlbold A\ \isactrlbold {\isasymcdot}\ \isaconst{ofam}\ \isabound{x}\ \isactrlbold B{\isacharparenright}{\kern0pt}}%
}%
\SNIP{Hybrids-Paper-Statements:thm:rkr-ati-not-admissible-0}{%
\isakeywordONE{thm}\isamarkupfalse%
\ rkr{\isacharunderscore}{\kern0pt}ati{\isacharunderscore}{\kern0pt}not{\isacharunderscore}{\kern0pt}admissible%
\isanewline%
}%
\SNIP{Hybrids-Paper-Statements:thm:rkr-ati-not-admissible-1}{%
\isa{{\isasymnot}\ {\isacharparenleft}{\kern0pt}{\isasymforall}\isabound{{\isasymGamma}}\ \isabound{u}{\isachardot}{\kern0pt}\ \isaconst{rkr{\isacharunderscore}{\kern0pt}ent}\ \isabound{{\isasymGamma}}\ {\isacharparenleft}{\kern0pt}\isactrlbold A\ \isactrlbold {\isasymcdot}\ {\isacharparenleft}{\kern0pt}\isactrlbold {\isasymlambda}{\isacharparenleft}{\kern0pt}{\isacharparenleft}{\kern0pt}{\isasymupharpoonleft}\isabound{u}{\isacharparenright}{\kern0pt}\ \isactrlbold {\isasymcdot}\ \isactrlbold v\isactrlsub {\isadigit{0}}\ \isactrlbold B{\isacharparenright}{\kern0pt}{\isacharparenright}{\kern0pt}{\isacharparenright}{\kern0pt}\ {\isasymlongrightarrow}\ \isaconst{rkr{\isacharunderscore}{\kern0pt}ent}\ \isabound{{\isasymGamma}}\ {\isacharparenleft}{\kern0pt}\isactrlbold A\ \isactrlbold {\isasymcdot}\ \isabound{u}\ \isactrlbold B{\isacharparenright}{\kern0pt}{\isacharparenright}{\kern0pt}}%
}%
\SNIP{Hybrids-Paper-Statements:context:oga+1-0}{%
\isakeywordONE{context}\isamarkupfalse%
\ oga%
}%
\SNIP{Hybrids-Paper-Statements:thm:grk-vs-oga-0}{%
\isakeywordONE{thm}\isamarkupfalse%
\ grk{\isacharunderscore}{\kern0pt}vs{\isacharunderscore}{\kern0pt}oga%
\isanewline%
}%
\SNIP{Hybrids-Paper-Statements:thm:grk-vs-oga-1}{%
\isa{{\isasymexists}\isabound{x}{\isachardot}{\kern0pt}\ \isabound{x}\ {\isasymin}\ {\isacharminus}{\kern0pt}\ \isaconst{diagK}\ {\isasymand}\ {\isasymnot}\ \isaconst{grk{\isacharunderscore}{\kern0pt}ent}\ {\isacharbraceleft}{\kern0pt}{\isacharbar}{\kern0pt}{\isacharbar}{\kern0pt}{\isacharbraceright}{\kern0pt}\ {\isacharparenleft}{\kern0pt}\isactrlbold A\ \isactrlbold {\isasymcdot}\ \isaconst{rga{\isachardot}{\kern0pt}ofam}\ \isabound{x}\ \isactrlbold B{\isacharparenright}{\kern0pt}\ {\isasymand}\ {\isasymemptyset}\ {\isasymturnstile}\ \isactrlbold A\ \isactrlbold {\isasymcdot}\ \isaconst{rga{\isachardot}{\kern0pt}ofam}\ \isabound{x}\ \isactrlbold B}%
}%
\SNIP{Hybrids-Paper-Statements:context:gcalc-ati-0}{%
\isakeywordONE{context}\isamarkupfalse%
\ gcalc{\isacharunderscore}{\kern0pt}ati%
}%
\SNIP{Hybrids-Paper-Statements:thm:grk-vs-ati-0}{%
\isakeywordONE{thm}\isamarkupfalse%
\ grk{\isacharunderscore}{\kern0pt}vs{\isacharunderscore}{\kern0pt}ati%
\isanewline%
}%
\SNIP{Hybrids-Paper-Statements:thm:grk-vs-ati-1}{%
\isa{{\isasymexists}\isabound{x}{\isachardot}{\kern0pt}\ \isabound{x}\ {\isasymin}\ {\isacharminus}{\kern0pt}\ \isaconst{diagK}\ {\isasymand}\ {\isasymnot}\ \isaconst{grk{\isacharunderscore}{\kern0pt}ent}\ {\isacharbraceleft}{\kern0pt}{\isacharbar}{\kern0pt}{\isacharbar}{\kern0pt}{\isacharbraceright}{\kern0pt}\ {\isacharparenleft}{\kern0pt}\isactrlbold A\ \isactrlbold {\isasymcdot}\ \isaconst{rga{\isachardot}{\kern0pt}ofam}\ \isabound{x}\ \isactrlbold B{\isacharparenright}{\kern0pt}\ {\isasymand}\ {\isasymemptyset}\ {\isasymturnstile}\ \isactrlbold A\ \isactrlbold {\isasymcdot}\ \isaconst{rga{\isachardot}{\kern0pt}ofam}\ \isabound{x}\ \isactrlbold B}%
}%
\SNIP{Hybrids-Paper-Statements:context:sri-hostv-0}{%
\isakeywordONE{context}\isamarkupfalse%
\ sri{\isacharunderscore}{\kern0pt}hostv%
}%
\SNIP{Hybrids-Paper-Statements:thm:sri-L-iff-top-0}{%
\isakeywordONE{thm}\isamarkupfalse%
\ sri{\isacharunderscore}{\kern0pt}L{\isacharunderscore}{\kern0pt}iff{\isacharunderscore}{\kern0pt}top%
\isanewline%
}%
\SNIP{Hybrids-Paper-Statements:thm:sri-L-iff-top-1}{%
\isa{{\isasymlbrakk}\isavar{k}\ {\isasymin}\ \isafree{E}{\isacharsemicolon}{\kern0pt}\ \isaconst{length}\ \isavar{ns}\ {\isacharequal}{\kern0pt}\ \isafree{ar}\ \isavar{k}{\isasymrbrakk}\ {\isasymLongrightarrow}\ \isaconst{sri{\isacharunderscore}{\kern0pt}L}\ {\isacharparenleft}{\kern0pt}\isafree{lv}\ \isavar{k}{\isacharparenright}{\kern0pt}\ {\isacharparenleft}{\kern0pt}\isafree{ante}\ \isavar{k}\ {\isacharparenleft}{\kern0pt}\isaconst{map}\ \isaconst{trm{\isacharunderscore}{\kern0pt}num}\ \isavar{ns}{\isacharparenright}{\kern0pt}{\isacharparenright}{\kern0pt}\ {\isacharequal}{\kern0pt}\ {\isacharparenleft}{\kern0pt}{\isasymexists}\isabound{s}{\isachardot}{\kern0pt}\ \isaconst{rkT}\ \isabound{s}\ {\isacharparenleft}{\kern0pt}\isafree{ante}\ \isavar{k}\ {\isacharparenleft}{\kern0pt}\isaconst{map}\ \isaconst{trm{\isacharunderscore}{\kern0pt}num}\ \isavar{ns}{\isacharparenright}{\kern0pt}{\isacharparenright}{\kern0pt}\ {\isasymlbrace}\isaconst{True}{\isasymrbrace}{\isacharparenright}{\kern0pt}}%
}%
\SNIP{Hybrids-Paper-Statements:thm:sri-R-val-host-0}{%
\isakeywordONE{thm}\isamarkupfalse%
\ sri{\isacharunderscore}{\kern0pt}R{\isacharunderscore}{\kern0pt}val{\isacharunderscore}{\kern0pt}host%
\isanewline%
}%
\SNIP{Hybrids-Paper-Statements:thm:sri-R-val-host-1}{%
\isa{{\isasymexists}\isabound{s}{\isachardot}{\kern0pt}\ \isaconst{rko}\ \isavar{L}\ \isavar{Kp}\ \isabound{s}\ {\isacharparenleft}{\kern0pt}\isafree{sR}\ \isavar{r}\ \isactrlbold {\isasymcdot}\ {\isacharparenleft}{\kern0pt}\isactrlbold n\isavar{a}{\isacharparenright}{\kern0pt}\ \isactrlbold {\isasymcdot}\ {\isacharparenleft}{\kern0pt}\isactrlbold n\isavar{b}{\isacharparenright}{\kern0pt}{\isacharparenright}{\kern0pt}\ {\isasymlbrace}\isafree{slt}\ \isavar{r}\ \isavar{a}\ \isavar{b}{\isasymrbrace}}%
}%
\SNIP{Hybrids-Paper-Statements:thm:sri-acc-conj-0}{%
\isakeywordONE{thm}\isamarkupfalse%
\ sri{\isacharunderscore}{\kern0pt}acc{\isacharunderscore}{\kern0pt}conj%
\isanewline%
}%
\SNIP{Hybrids-Paper-Statements:thm:sri-acc-conj-1}{%
\isa{\isaconst{rko}\ \isavar{L}\ \isavar{Kp}\ \isavar{s}\ {\isacharparenleft}{\kern0pt}\isaconst{sri{\isacharunderscore}{\kern0pt}acc}\ {\isacharparenleft}{\kern0pt}\isafree{sR}\ \isavar{r}{\isacharparenright}{\kern0pt}\ \isactrlbold {\isasymcdot}\ {\isacharparenleft}{\kern0pt}\isactrlbold n\isavar{b}{\isacharparenright}{\kern0pt}\ \isactrlbold {\isasymand}\ \isavar{{\isasympsi}}{\isacharparenright}{\kern0pt}\ {\isasymlbrace}\isaconst{True}{\isasymrbrace}\ {\isasymLongrightarrow}\ \isavar{b}\ {\isasymin}\ \isaconst{sri{\isacharunderscore}{\kern0pt}accs}\ \isavar{r}}%
}%
\SNIP{Hybrids-Paper-Statements:thm:sri-lvl-down-0}{%
\isakeywordONE{thm}\isamarkupfalse%
\ sri{\isacharunderscore}{\kern0pt}lvl{\isacharunderscore}{\kern0pt}down%
\isanewline%
}%
\SNIP{Hybrids-Paper-Statements:thm:sri-lvl-down-1}{%
\isa{{\isasymlbrakk}\isavar{k}\ {\isasymin}\ \isafree{E}{\isacharsemicolon}{\kern0pt}\ \isaconst{length}\ \isavar{ns}\ {\isacharequal}{\kern0pt}\ \isafree{ar}\ \isavar{k}{\isacharsemicolon}{\kern0pt}\ \isaconst{rkT}\ \isavar{s}\ {\isacharparenleft}{\kern0pt}\isafree{ante}\ \isavar{k}\ {\isacharparenleft}{\kern0pt}\isaconst{map}\ \isaconst{trm{\isacharunderscore}{\kern0pt}num}\ \isavar{ns}{\isacharparenright}{\kern0pt}{\isacharparenright}{\kern0pt}\ {\isasymlbrace}\isaconst{True}{\isasymrbrace}{\isasymrbrakk}\ {\isasymLongrightarrow}\ \isaconst{sri{\isacharunderscore}{\kern0pt}L}\ {\isacharparenleft}{\kern0pt}\isafree{lv}\ \isavar{k}{\isacharparenright}{\kern0pt}\ {\isacharparenleft}{\kern0pt}\isafree{ante}\ \isavar{k}\ {\isacharparenleft}{\kern0pt}\isaconst{map}\ \isaconst{trm{\isacharunderscore}{\kern0pt}num}\ \isavar{ns}{\isacharparenright}{\kern0pt}{\isacharparenright}{\kern0pt}}%
}%
\SNIP{Hybrids-Paper-Statements:context:sri-host-lv-0}{%
\isakeywordONE{context}\isamarkupfalse%
\ sri{\isacharunderscore}{\kern0pt}host{\isacharunderscore}{\kern0pt}lv%
}%
\SNIP{Hybrids-Paper-Statements:thm:sri-LO-agree-0}{%
\isakeywordONE{thm}\isamarkupfalse%
\ sri{\isacharunderscore}{\kern0pt}LO{\isacharunderscore}{\kern0pt}agree%
\isanewline%
}%
\SNIP{Hybrids-Paper-Statements:thm:sri-LO-agree-1}{%
\isa{{\isasymlbrakk}\isavar{k}\ {\isasymin}\ \isafree{E}{\isacharsemicolon}{\kern0pt}\ \isaconst{length}\ \isavar{ns}\ {\isacharequal}{\kern0pt}\ \isafree{ar}\ \isavar{k}{\isasymrbrakk}\ {\isasymLongrightarrow}\ \isaconst{sri{\isacharunderscore}{\kern0pt}LO}\ {\isacharparenleft}{\kern0pt}\isafree{lv}\ \isavar{k}{\isacharparenright}{\kern0pt}\ {\isacharparenleft}{\kern0pt}\isafree{ante}\ \isavar{k}\ {\isacharparenleft}{\kern0pt}\isaconst{map}\ \isaconst{trm{\isacharunderscore}{\kern0pt}num}\ \isavar{ns}{\isacharparenright}{\kern0pt}{\isacharparenright}{\kern0pt}\ {\isacharequal}{\kern0pt}\ \isaconst{sri{\isacharunderscore}{\kern0pt}L}\ {\isacharparenleft}{\kern0pt}\isafree{lv}\ \isavar{k}{\isacharparenright}{\kern0pt}\ {\isacharparenleft}{\kern0pt}\isafree{ante}\ \isavar{k}\ {\isacharparenleft}{\kern0pt}\isaconst{map}\ \isaconst{trm{\isacharunderscore}{\kern0pt}num}\ \isavar{ns}{\isacharparenright}{\kern0pt}{\isacharparenright}{\kern0pt}}%
}%
\SNIP{Hybrids-Paper-Statements:thm:sri-LO-top-0}{%
\isakeywordONE{thm}\isamarkupfalse%
\ sri{\isacharunderscore}{\kern0pt}LO{\isacharunderscore}{\kern0pt}top%
\isanewline%
}%
\SNIP{Hybrids-Paper-Statements:thm:sri-LO-top-1}{%
\isa{\isaconst{rkTO}\ {\isacharequal}{\kern0pt}\ \isaconst{rkT}}%
}%
\SNIP{Hybrids-Paper-Statements:context:sri-ord-0}{%
\isakeywordONE{context}\isamarkupfalse%
\ sri{\isacharunderscore}{\kern0pt}ord%
}%
\SNIP{Hybrids-Paper-Statements:thm:sri-accs-def-0}{%
\isakeywordONE{thm}\isamarkupfalse%
\ sri{\isacharunderscore}{\kern0pt}accs{\isacharunderscore}{\kern0pt}def%
\isanewline%
}%
\SNIP{Hybrids-Paper-Statements:thm:sri-accs-def-1}{%
\isa{\isaconst{sri{\isacharunderscore}{\kern0pt}accs}\ \isavar{r}\ {\isacharequal}{\kern0pt}\ \isaconst{Wellfounded{\isachardot}{\kern0pt}acc}\ {\isacharbraceleft}{\kern0pt}{\isacharparenleft}{\kern0pt}\isabound{x}{\isacharcomma}{\kern0pt}\ \isabound{y}{\isacharparenright}{\kern0pt}{\isachardot}{\kern0pt}\ \isafree{slt}\ \isavar{r}\ \isabound{x}\ \isabound{y}{\isacharbraceright}{\kern0pt}}%
}%
\SNIP{Hybrids-Paper-Statements:thm:sri-ltw-def-0}{%
\isakeywordONE{thm}\isamarkupfalse%
\ sri{\isacharunderscore}{\kern0pt}ltw{\isacharunderscore}{\kern0pt}def%
\isanewline%
}%
\SNIP{Hybrids-Paper-Statements:thm:sri-ltw-def-1}{%
\isa{\isaconst{sri{\isacharunderscore}{\kern0pt}ltw}\ \isavar{r}\ {\isacharequal}{\kern0pt}\ {\isacharbraceleft}{\kern0pt}{\isacharparenleft}{\kern0pt}\isabound{a}{\isacharcomma}{\kern0pt}\ \isabound{b}{\isacharparenright}{\kern0pt}{\isachardot}{\kern0pt}\ \isafree{slt}\ \isavar{r}\ \isabound{a}\ \isabound{b}\ {\isasymand}\ \isabound{b}\ {\isasymin}\ \isaconst{sri{\isacharunderscore}{\kern0pt}accs}\ \isavar{r}{\isacharbraceright}{\kern0pt}}%
}%
\SNIP{Hybrids-Paper-Statements:thm:sri-lex-def-0}{%
\isakeywordONE{thm}\isamarkupfalse%
\ sri{\isacharunderscore}{\kern0pt}lex{\isacharunderscore}{\kern0pt}def%
\isanewline%
}%
\SNIP{Hybrids-Paper-Statements:thm:sri-lex-def-1}{%
\isa{\isaconst{sri{\isacharunderscore}{\kern0pt}lex}\ {\isacharequal}{\kern0pt}\ {\isacharbraceleft}{\kern0pt}{\isacharparenleft}{\kern0pt}{\isacharparenleft}{\kern0pt}\isabound{r{\isadigit{1}}}{\isacharcomma}{\kern0pt}\ \isabound{a}{\isacharparenright}{\kern0pt}{\isacharcomma}{\kern0pt}\ \isabound{r{\isadigit{2}}}{\isacharcomma}{\kern0pt}\ \isabound{b}{\isacharparenright}{\kern0pt}{\isachardot}{\kern0pt}\ \isabound{r{\isadigit{1}}}\ {\isacharless}{\kern0pt}\ \isabound{r{\isadigit{2}}}\ {\isasymor}\ \isabound{r{\isadigit{1}}}\ {\isacharequal}{\kern0pt}\ \isabound{r{\isadigit{2}}}\ {\isasymand}\ {\isacharparenleft}{\kern0pt}\isabound{a}{\isacharcomma}{\kern0pt}\ \isabound{b}{\isacharparenright}{\kern0pt}\ {\isasymin}\ \isaconst{sri{\isacharunderscore}{\kern0pt}ltw}\ \isabound{r{\isadigit{1}}}{\isacharbraceright}{\kern0pt}}%
}%
\SNIP{Hybrids-Paper-Statements:thm:sri-lex-wf-0}{%
\isakeywordONE{thm}\isamarkupfalse%
\ sri{\isacharunderscore}{\kern0pt}lex{\isacharunderscore}{\kern0pt}wf%
\isanewline%
}%
\SNIP{Hybrids-Paper-Statements:thm:sri-lex-wf-1}{%
\isa{\isaconst{wf}\ \isaconst{sri{\isacharunderscore}{\kern0pt}lex}}%
}%
\SNIP{Hybrids-Paper-Statements:setup:8aee8f4e5871446c-0-0}{%
hps{\isacharunderscore}{\kern0pt}prefer\ {\isacharbrackleft}{\kern0pt}{\isachardoublequote}{\kern0pt}gma{\isacharunderscore}{\kern0pt}ex{\isacharunderscore}{\kern0pt}A{\isadigit{0}}{\isachardoublequote}{\kern0pt}{\isacharcomma}{\kern0pt}\ {\isachardoublequote}{\kern0pt}gpg{\isacharunderscore}{\kern0pt}ctl{\isacharunderscore}{\kern0pt}idf{\isachardoublequote}{\kern0pt}{\isacharcomma}{\kern0pt}\ {\isachardoublequote}{\kern0pt}gpg{\isacharunderscore}{\kern0pt}ctl{\isacharunderscore}{\kern0pt}PiNN{\isachardoublequote}{\kern0pt}{\isacharbrackright}{\kern0pt}%
}%
\SNIP{Hybrids-Paper-Statements:setup:8aee8f4e5871446c-0}{%
\isakeywordONE{setup}\isamarkupfalse%
\ {\Cartouche{Hybrids-Paper-Statements:setup:8aee8f4e5871446c}{0}{0}}%
\endisatagML
{\isafoldML}%
\isadelimML%
}%
\SNIP{Hybrids-Paper-Statements:context:gzf-evalA-0}{%
\isakeywordONE{context}\isamarkupfalse%
\ gzf{\isacharunderscore}{\kern0pt}evalA%
}%
\SNIP{Hybrids-Paper-Statements:thm:gtg-chain-1-iff-0}{%
\isakeywordONE{thm}\isamarkupfalse%
\ gtg{\isacharunderscore}{\kern0pt}chain{\isacharunderscore}{\kern0pt}{\isadigit{1}}{\isacharunderscore}{\kern0pt}iff%
\isanewline%
}%
\SNIP{Hybrids-Paper-Statements:thm:gtg-chain-1-iff-1}{%
\isa{\isaconst{gtg{\isacharunderscore}{\kern0pt}chain}\ \isafree{mem}\ {\isacharparenleft}{\kern0pt}\isaconst{Suc}\ {\isadigit{0}}{\isacharparenright}{\kern0pt}\ {\isacharequal}{\kern0pt}\ {\isacharparenleft}{\kern0pt}{\isasymexists}\isabound{{\isasymeta}}{\isachardot}{\kern0pt}\ \isaconst{gml{\isacharunderscore}{\kern0pt}psat}\ \isabound{{\isasymeta}}\ \isaconst{gml{\isacharunderscore}{\kern0pt}uZ}\ \isaconst{True}{\isacharparenright}{\kern0pt}}%
}%
\SNIP{Hybrids-Paper-Statements:context:gtg-modelN-0}{%
\isakeywordONE{context}\isamarkupfalse%
\ gtg{\isacharunderscore}{\kern0pt}modelN%
}%
\SNIP{Hybrids-Paper-Statements:thm:gtg-sound-0}{%
\isakeywordONE{thm}\isamarkupfalse%
\ gtg{\isacharunderscore}{\kern0pt}sound%
\isanewline%
}%
\SNIP{Hybrids-Paper-Statements:thm:gtg-sound-1}{%
\isa{\isaconst{gtg{\isacharunderscore}{\kern0pt}le}\ \isavar{lv}\ {\isacharparenleft}{\kern0pt}\isaconst{TwN}\ \isafree{n}{\isacharparenright}{\kern0pt}\ {\isasymLongrightarrow}\ {\isasymnot}\ \isaconst{gtg{\isacharunderscore}{\kern0pt}ent}\ \isavar{gp}\ \isavar{lv}\ {\isacharbraceleft}{\kern0pt}{\isacharbar}{\kern0pt}{\isacharbar}{\kern0pt}{\isacharbraceright}{\kern0pt}\ {\isacharparenleft}{\kern0pt}\isactrlbold {\isadigit{0}}\ \isactrlbold {\isacharequal}{\kern0pt}\ \isactrlbold {\isadigit{1}}{\isacharparenright}{\kern0pt}}%
}%
\SNIP{Hybrids-Paper-Statements:context:gtg-pibCh-0}{%
\isakeywordONE{context}\isamarkupfalse%
\ gtg{\isacharunderscore}{\kern0pt}pibCh%
}%
\SNIP{Hybrids-Paper-Statements:thm:gtg-rel-ac-0}{%
\isakeywordONE{thm}\isamarkupfalse%
\ gtg{\isacharunderscore}{\kern0pt}rel{\isacharunderscore}{\kern0pt}ac%
\isanewline%
}%
\SNIP{Hybrids-Paper-Statements:thm:gtg-rel-ac-1}{%
\isa{{\isasymlbrakk}\isaconst{wfcW}\ \isafree{W}\ \isavar{{\isasymDelta}}{\isacharsemicolon}{\kern0pt}\ {\isasymAnd}\isabound{i}{\isachardot}{\kern0pt}\ \isavar{{\isasymDelta}}\ {\isasymturnstile}\ \isafree{sS}\ {\isacharparenleft}{\kern0pt}\isavar{{\isasymsigma}}\ \isabound{i}{\isacharparenright}{\kern0pt}{\isacharsemicolon}{\kern0pt}\ \isavar{{\isasymsigma}}\ \isavar{K}\ {\isacharequal}{\kern0pt}\ \isavar{U}{\isacharsemicolon}{\kern0pt}\ \isavar{{\isasymDelta}}\ {\isasymturnstile}\ \isaconst{gml{\isacharunderscore}{\kern0pt}Univ{\isadigit{0}}}\ \isavar{U}{\isasymrbrakk}\ {\isasymLongrightarrow}\ \isavar{{\isasymDelta}}\ {\isasymturnstile}\ \isaconst{gtg{\isacharunderscore}{\kern0pt}R}\ \isavar{K}\ \isavar{{\isasymsigma}}\ {\isacharparenleft}{\kern0pt}\isaconst{zf{\isacharunderscore}{\kern0pt}syntax{\isachardot}{\kern0pt}zf{\isacharunderscore}{\kern0pt}ac}\ {\isasymlbrace}\isaconst{roNot}{\isasymrbrace}\ {\isasymlbrace}\isaconst{roOr}{\isasymrbrace}\ {\isasymlbrace}\isaconst{roEq}{\isasymrbrace}\ {\isadigit{1}}{\isadigit{0}}\ {\isadigit{1}}{\isadigit{1}}{\isacharparenright}{\kern0pt}}%
}%
\SNIP{Hybrids-Paper-Statements:context:gtg-pibC-0}{%
\isakeywordONE{context}\isamarkupfalse%
\ gtg{\isacharunderscore}{\kern0pt}pibC%
}%
\SNIP{Hybrids-Paper-Statements:thm:gtg-univ-zfc-0}{%
\isakeywordONE{thm}\isamarkupfalse%
\ gtg{\isacharunderscore}{\kern0pt}univ{\isacharunderscore}{\kern0pt}zfc%
\isanewline%
}%
\SNIP{Hybrids-Paper-Statements:thm:gtg-univ-zfc-1}{%
\isa{{\isasymlbrakk}\isaconst{wfcW}\ \isafree{W}\ \isavar{{\isasymDelta}}{\isacharsemicolon}{\kern0pt}\ \isavar{{\isasymDelta}}\ {\isasymturnstile}\ \isafree{sS}\ \isavar{U}{\isacharsemicolon}{\kern0pt}\ \isavar{{\isasymDelta}}\ {\isasymturnstile}\ \isaconst{gml{\isacharunderscore}{\kern0pt}Univ{\isadigit{0}}}\ \isavar{U}{\isacharsemicolon}{\kern0pt}\ \isaconst{gtg{\isacharunderscore}{\kern0pt}zfcax}\ \isavar{ax}{\isasymrbrakk}\ {\isasymLongrightarrow}\ \isavar{{\isasymDelta}}\ {\isasymturnstile}\ \isaconst{gzms}\ {\isacharbrackleft}{\kern0pt}\isavar{U}{\isacharbrackright}{\kern0pt}\ {\isasymdownharpoonleft}\ \isaconst{gz{\isacharunderscore}{\kern0pt}tr}\ {\isacharparenleft}{\kern0pt}\isaconst{gtg{\isacharunderscore}{\kern0pt}rz}\ {\isadigit{0}}\ \isavar{ax}{\isacharparenright}{\kern0pt}}%
}%
\SNIP{Hybrids-Paper-Statements:context:gz-fpmodel-core-0}{%
\isakeywordONE{context}\isamarkupfalse%
\ gz{\isacharunderscore}{\kern0pt}fpmodel{\isacharunderscore}{\kern0pt}core%
}%
\SNIP{Hybrids-Paper-Statements:thm:gtg-univ-zfc-true-0}{%
\isakeywordONE{thm}\isamarkupfalse%
\ gtg{\isacharunderscore}{\kern0pt}univ{\isacharunderscore}{\kern0pt}zfc{\isacharunderscore}{\kern0pt}true%
\isanewline%
}%
\SNIP{Hybrids-Paper-Statements:thm:gtg-univ-zfc-true-1}{%
\isa{{\isasymlbrakk}\isaconst{gml{\isacharunderscore}{\kern0pt}psat}\ {\isacharparenleft}{\kern0pt}{\isasymlambda}{\isacharunderscore}{\kern0pt}{\isachardot}{\kern0pt}\ \isavar{u}{\isacharparenright}{\kern0pt}\ \isaconst{gml{\isacharunderscore}{\kern0pt}uZ}\ \isaconst{True}{\isacharsemicolon}{\kern0pt}\ \isaconst{gtg{\isacharunderscore}{\kern0pt}zfcax}\ \isavar{ax}{\isasymrbrakk}\ {\isasymLongrightarrow}\ \isaconst{gtg{\isacharunderscore}{\kern0pt}zv}\ {\isacharparenleft}{\kern0pt}{\isasymlambda}\isabound{z}{\isachardot}{\kern0pt}\ \isafree{mem}\ \isabound{z}\ \isavar{u}{\isacharparenright}{\kern0pt}\ \isafree{mem}\ \isavar{{\isasymeta}}\ \isavar{ax}}%
}%
\SNIP{Hybrids-Paper-Statements:thm:gtg-chain-top-zfc-0}{%
\isakeywordONE{thm}\isamarkupfalse%
\ gtg{\isacharunderscore}{\kern0pt}chain{\isacharunderscore}{\kern0pt}top{\isacharunderscore}{\kern0pt}zfc%
\isanewline%
}%
\SNIP{Hybrids-Paper-Statements:thm:gtg-chain-top-zfc-1}{%
\isa{\isaconst{gtg{\isacharunderscore}{\kern0pt}chain}\ \isafree{mem}\ {\isacharparenleft}{\kern0pt}\isaconst{Suc}\ {\isacharparenleft}{\kern0pt}\isaconst{Suc}\ \isavar{k}{\isacharparenright}{\kern0pt}{\isacharparenright}{\kern0pt}\ {\isasymLongrightarrow}\ {\isasymexists}\isabound{u}{\isachardot}{\kern0pt}\ \isaconst{gml{\isacharunderscore}{\kern0pt}psat}\ {\isacharparenleft}{\kern0pt}{\isasymlambda}{\isacharunderscore}{\kern0pt}{\isachardot}{\kern0pt}\ \isabound{u}{\isacharparenright}{\kern0pt}\ \isaconst{gml{\isacharunderscore}{\kern0pt}uZ}\ \isaconst{True}\ {\isasymand}\ \isaconst{gtg{\isacharunderscore}{\kern0pt}zv}\ {\isacharparenleft}{\kern0pt}{\isasymlambda}\isabound{z}{\isachardot}{\kern0pt}\ \isafree{mem}\ \isabound{z}\ \isabound{u}{\isacharparenright}{\kern0pt}\ \isafree{mem}\ \isavar{{\isasymeta}}\ {\isacharparenleft}{\kern0pt}\isaconst{gtg{\isacharunderscore}{\kern0pt}cT}\ \isavar{k}{\isacharparenright}{\kern0pt}\ {\isasymand}\ {\isacharparenleft}{\kern0pt}{\isasymforall}\isabound{ax}{\isachardot}{\kern0pt}\ \isaconst{gtg{\isacharunderscore}{\kern0pt}zfcax}\ \isabound{ax}\ {\isasymlongrightarrow}\ \isaconst{gtg{\isacharunderscore}{\kern0pt}zv}\ {\isacharparenleft}{\kern0pt}{\isasymlambda}\isabound{z}{\isachardot}{\kern0pt}\ \isafree{mem}\ \isabound{z}\ \isabound{u}{\isacharparenright}{\kern0pt}\ \isafree{mem}\ \isavar{{\isasymeta}}\ \isabound{ax}{\isacharparenright}{\kern0pt}}%
}%
\SNIP{Hybrids-Paper-Statements:context:cz-zfa-0}{%
\isakeywordONE{context}\isamarkupfalse%
\ cz{\isacharunderscore}{\kern0pt}zfa%
}%
\SNIP{Hybrids-Paper-Statements:thm:gtgc-ConE-fin-0}{%
\isakeywordONE{thm}\isamarkupfalse%
\ gtgc{\isacharunderscore}{\kern0pt}ConE{\isacharunderscore}{\kern0pt}fin%
\isanewline%
}%
\SNIP{Hybrids-Paper-Statements:thm:gtgc-ConE-fin-1}{%
\isa{{\isasymlbrakk}{\isasymAnd}\isabound{{\isasymDelta}}{\isachardot}{\kern0pt}\ \isaconst{wfcW}\ \isafree{W}\ \isabound{{\isasymDelta}}\ {\isasymLongrightarrow}\ \isabound{{\isasymDelta}}\ {\isasymturnstile}\ \isaconst{gz{\isacharunderscore}{\kern0pt}tr}\ {\isacharparenleft}{\kern0pt}\isaconst{zf{\isacharunderscore}{\kern0pt}syntax{\isachardot}{\kern0pt}zf{\isacharunderscore}{\kern0pt}inf}\ {\isasymlbrace}\isaconst{roNot}{\isasymrbrace}\ {\isasymlbrace}\isaconst{roOr}{\isasymrbrace}\ {\isasymlbrace}\isaconst{roEq}{\isasymrbrace}\ {\isadigit{1}}{\isadigit{0}}\ {\isadigit{1}}{\isadigit{1}}{\isacharparenright}{\kern0pt}{\isacharsemicolon}{\kern0pt}\ {\isasymAnd}\isabound{{\isasymphi}}{\isachardot}{\kern0pt}\ \isabound{{\isasymphi}}\ {\isasymin}\ \isaconst{set}\ \isavar{Ps}\ {\isasymLongrightarrow}\ \isaconst{zf{\isacharunderscore}{\kern0pt}syntax{\isachardot}{\kern0pt}zz{\isacharunderscore}{\kern0pt}zwf}\ {\isasymlbrace}\isaconst{roNot}{\isasymrbrace}\ {\isasymlbrace}\isaconst{roOr}{\isasymrbrace}\ {\isasymlbrace}\isaconst{roEq}{\isasymrbrace}\ {\isadigit{1}}{\isadigit{0}}\ {\isadigit{1}}{\isadigit{1}}\ \isabound{{\isasymphi}}\ {\isasymand}\ \isaconst{Syntax{\isacharunderscore}{\kern0pt}Term{\isachardot}{\kern0pt}closed}\ \isabound{{\isasymphi}}\ {\isasymand}\ {\isacharparenleft}{\kern0pt}{\isasymforall}\isabound{{\isasymDelta}}{\isachardot}{\kern0pt}\ \isaconst{wfcW}\ \isafree{W}\ \isabound{{\isasymDelta}}\ {\isasymlongrightarrow}\ \isabound{{\isasymDelta}}\ {\isasymturnstile}\ \isaconst{gz{\isacharunderscore}{\kern0pt}tr}\ \isabound{{\isasymphi}}{\isacharparenright}{\kern0pt}{\isasymrbrakk}\ {\isasymLongrightarrow}\ {\isasymemptyset}\ {\isasymturnstile}\ \isaconst{rga{\isachardot}{\kern0pt}ConOf}\ {\isacharparenleft}{\kern0pt}\isaconst{rga{\isachardot}{\kern0pt}iChkD}\ {\isacharparenleft}{\kern0pt}\isaconst{rga{\isachardot}{\kern0pt}drvChkIdxG}\ {\isacharparenleft}{\kern0pt}\isaconst{rga{\isachardot}{\kern0pt}gtgc{\isacharunderscore}{\kern0pt}tbl}\ \isavar{Ps}{\isacharparenright}{\kern0pt}{\isacharparenright}{\kern0pt}{\isacharparenright}{\kern0pt}\ \isaconst{rga{\isachardot}{\kern0pt}cz{\isacharunderscore}{\kern0pt}badE}}%
}%
\SNIP{Hybrids-Paper-Statements:context:fo-struct-0}{%
\isakeywordONE{context}\isamarkupfalse%
\ fo{\isacharunderscore}{\kern0pt}struct%
}%
\SNIP{Hybrids-Paper-Statements:thm:satx-iff-def-0}{%
\isakeywordONE{thm}\isamarkupfalse%
\ satx{\isacharunderscore}{\kern0pt}iff{\isacharunderscore}{\kern0pt}def%
\isanewline%
}%
\SNIP{Hybrids-Paper-Statements:thm:satx-iff-def-1}{%
\isa{\isaconst{satx{\isacharunderscore}{\kern0pt}iff}\ \isavar{a}\ \isavar{b}\ {\isasymequiv}\ {\isacharparenleft}{\kern0pt}\isavar{a}\ \isactrlbold {\isasymlongrightarrow}\ \isavar{b}{\isacharparenright}{\kern0pt}\ \isactrlbold {\isasymand}\ {\isacharparenleft}{\kern0pt}\isavar{b}\ \isactrlbold {\isasymlongrightarrow}\ \isavar{a}{\isacharparenright}{\kern0pt}}%
}%
\SNIP{Hybrids-Paper-Statements:thm:satx-axNeg-def-0}{%
\isakeywordONE{thm}\isamarkupfalse%
\ satx{\isacharunderscore}{\kern0pt}axNeg{\isacharunderscore}{\kern0pt}def%
\isanewline%
}%
\SNIP{Hybrids-Paper-Statements:thm:satx-axNeg-def-1}{%
\isa{\isaconst{satx{\isacharunderscore}{\kern0pt}axNeg}\ {\isasymequiv}\ \isactrlbold A\ \isactrlbold {\isasymcdot}\ {\isacharparenleft}{\kern0pt}\isactrlbold {\isasymlambda}\isafree{Qf}\ {\isacharparenleft}{\kern0pt}\isactrlbold {\isasymlambda}\isaconst{satx{\isacharunderscore}{\kern0pt}iff}\ {\isacharparenleft}{\kern0pt}\isaconst{zsx{\isacharunderscore}{\kern0pt}Sat}\ {\isacharparenleft}{\kern0pt}\isaconst{rga{\isachardot}{\kern0pt}mkNegS}\ {\isacharparenleft}{\kern0pt}\isaconst{trmVar}\ {\isadigit{1}}{\isacharparenright}{\kern0pt}{\isacharparenright}{\kern0pt}\ \isactrlbold v\isactrlsub {\isadigit{0}}{\isacharparenright}{\kern0pt}\ {\isacharparenleft}{\kern0pt}\isactrlbold {\isasymnot}\isaconst{zsx{\isacharunderscore}{\kern0pt}Sat}\ {\isacharparenleft}{\kern0pt}\isaconst{trmVar}\ {\isadigit{1}}{\isacharparenright}{\kern0pt}\ \isactrlbold v\isactrlsub {\isadigit{0}}{\isacharparenright}{\kern0pt}{\isacharparenright}{\kern0pt}{\isacharparenright}{\kern0pt}}%
}%
\SNIP{Hybrids-Paper-Statements:thm:satx-axOr-def-0}{%
\isakeywordONE{thm}\isamarkupfalse%
\ satx{\isacharunderscore}{\kern0pt}axOr{\isacharunderscore}{\kern0pt}def%
\isanewline%
}%
\SNIP{Hybrids-Paper-Statements:thm:satx-axOr-def-1}{%
\isa{\isaconst{satx{\isacharunderscore}{\kern0pt}axOr}\ {\isasymequiv}\ \isactrlbold A\ \isactrlbold {\isasymcdot}\ {\isacharparenleft}{\kern0pt}\isactrlbold {\isasymlambda}\isactrlbold A\ \isactrlbold {\isasymcdot}\ {\isacharparenleft}{\kern0pt}\isactrlbold {\isasymlambda}\isafree{Qf}\ {\isacharparenleft}{\kern0pt}\isactrlbold {\isasymlambda}\isaconst{satx{\isacharunderscore}{\kern0pt}iff}\ {\isacharparenleft}{\kern0pt}\isaconst{zsx{\isacharunderscore}{\kern0pt}Sat}\ {\isacharparenleft}{\kern0pt}\isaconst{rga{\isachardot}{\kern0pt}mkOrS}\ {\isacharparenleft}{\kern0pt}\isaconst{trmVar}\ {\isadigit{2}}{\isacharparenright}{\kern0pt}\ {\isacharparenleft}{\kern0pt}\isaconst{trmVar}\ {\isadigit{1}}{\isacharparenright}{\kern0pt}{\isacharparenright}{\kern0pt}\ \isactrlbold v\isactrlsub {\isadigit{0}}{\isacharparenright}{\kern0pt}\ {\isacharparenleft}{\kern0pt}\isaconst{zsx{\isacharunderscore}{\kern0pt}Sat}\ {\isacharparenleft}{\kern0pt}\isaconst{trmVar}\ {\isadigit{2}}{\isacharparenright}{\kern0pt}\ \isactrlbold v\isactrlsub {\isadigit{0}}\ \isactrlbold {\isasymor}\ \isaconst{zsx{\isacharunderscore}{\kern0pt}Sat}\ {\isacharparenleft}{\kern0pt}\isaconst{trmVar}\ {\isadigit{1}}{\isacharparenright}{\kern0pt}\ \isactrlbold v\isactrlsub {\isadigit{0}}{\isacharparenright}{\kern0pt}{\isacharparenright}{\kern0pt}{\isacharparenright}{\kern0pt}{\isacharparenright}{\kern0pt}}%
}%
\SNIP{Hybrids-Paper-Statements:thm:satx-axAll-def-0}{%
\isakeywordONE{thm}\isamarkupfalse%
\ satx{\isacharunderscore}{\kern0pt}axAll{\isacharunderscore}{\kern0pt}def%
\isanewline%
}%
\SNIP{Hybrids-Paper-Statements:thm:satx-axAll-def-1}{%
\isa{\isaconst{satx{\isacharunderscore}{\kern0pt}axAll}\ {\isasymequiv}\ \isactrlbold A\ \isactrlbold {\isasymcdot}\ {\isacharparenleft}{\kern0pt}\isactrlbold {\isasymlambda}\isafree{Qf}\ {\isacharparenleft}{\kern0pt}\isactrlbold {\isasymlambda}\isaconst{satx{\isacharunderscore}{\kern0pt}iff}\ {\isacharparenleft}{\kern0pt}\isaconst{zsx{\isacharunderscore}{\kern0pt}Sat}\ {\isacharparenleft}{\kern0pt}\isaconst{rga{\isachardot}{\kern0pt}zsx{\isacharunderscore}{\kern0pt}mkAll}\ {\isacharparenleft}{\kern0pt}\isaconst{trmVar}\ {\isadigit{1}}{\isacharparenright}{\kern0pt}{\isacharparenright}{\kern0pt}\ \isactrlbold v\isactrlsub {\isadigit{0}}{\isacharparenright}{\kern0pt}\ {\isacharparenleft}{\kern0pt}\isafree{Qf}\ {\isacharparenleft}{\kern0pt}\isactrlbold {\isasymlambda}\isaconst{zsx{\isacharunderscore}{\kern0pt}Sat}\ {\isacharparenleft}{\kern0pt}\isaconst{trmVar}\ {\isadigit{2}}{\isacharparenright}{\kern0pt}\ {\isacharparenleft}{\kern0pt}\isafree{Ep}\ \isactrlbold v\isactrlsub {\isadigit{0}}\ {\isacharparenleft}{\kern0pt}\isaconst{trmVar}\ {\isadigit{1}}{\isacharparenright}{\kern0pt}{\isacharparenright}{\kern0pt}{\isacharparenright}{\kern0pt}{\isacharparenright}{\kern0pt}{\isacharparenright}{\kern0pt}{\isacharparenright}{\kern0pt}}%
}%
\SNIP{Hybrids-Paper-Statements:context:kur-fo-0}{%
\isakeywordONE{context}\isamarkupfalse%
\ kur{\isacharunderscore}{\kern0pt}fo%
}%
\SNIP{Hybrids-Paper-Statements:thm:satx-axIn-def-0}{%
\isakeywordONE{thm}\isamarkupfalse%
\ satx{\isacharunderscore}{\kern0pt}axIn{\isacharunderscore}{\kern0pt}def%
\isanewline%
}%
\SNIP{Hybrids-Paper-Statements:thm:satx-axIn-def-1}{%
\isa{\isaconst{satx{\isacharunderscore}{\kern0pt}axIn}\ {\isasymequiv}\ \isactrlbold A\ \isactrlbold {\isasymcdot}\ {\isacharparenleft}{\kern0pt}\isactrlbold {\isasymlambda}\isactrlbold A\ \isactrlbold {\isasymcdot}\ {\isacharparenleft}{\kern0pt}\isactrlbold {\isasymlambda}\isafree{sAll}\ {\isacharparenleft}{\kern0pt}\isactrlbold {\isasymlambda}\isaconst{kst{\isachardot}{\kern0pt}satx{\isacharunderscore}{\kern0pt}iff}\ {\isacharparenleft}{\kern0pt}\isaconst{kst{\isachardot}{\kern0pt}zsx{\isacharunderscore}{\kern0pt}Sat}\ {\isacharparenleft}{\kern0pt}\isaconst{rga{\isachardot}{\kern0pt}zsx{\isacharunderscore}{\kern0pt}mkIn}\ {\isacharparenleft}{\kern0pt}\isaconst{rga{\isachardot}{\kern0pt}zsx{\isacharunderscore}{\kern0pt}vc}\ {\isacharparenleft}{\kern0pt}\isaconst{trmVar}\ {\isadigit{2}}{\isacharparenright}{\kern0pt}{\isacharparenright}{\kern0pt}\ {\isacharparenleft}{\kern0pt}\isaconst{rga{\isachardot}{\kern0pt}zsx{\isacharunderscore}{\kern0pt}vc}\ {\isacharparenleft}{\kern0pt}\isaconst{trmVar}\ {\isadigit{1}}{\isacharparenright}{\kern0pt}{\isacharparenright}{\kern0pt}{\isacharparenright}{\kern0pt}\ \isactrlbold v\isactrlsub {\isadigit{0}}{\isacharparenright}{\kern0pt}\ {\isacharparenleft}{\kern0pt}\isafree{sMem}\ {\isacharparenleft}{\kern0pt}\isaconst{kfe{\isachardot}{\kern0pt}prj}\ {\isacharparenleft}{\kern0pt}\isaconst{trmVar}\ {\isadigit{2}}{\isacharparenright}{\kern0pt}\ \isactrlbold v\isactrlsub {\isadigit{0}}{\isacharparenright}{\kern0pt}\ {\isacharparenleft}{\kern0pt}\isaconst{kfe{\isachardot}{\kern0pt}prj}\ {\isacharparenleft}{\kern0pt}\isaconst{trmVar}\ {\isadigit{1}}{\isacharparenright}{\kern0pt}\ \isactrlbold v\isactrlsub {\isadigit{0}}{\isacharparenright}{\kern0pt}{\isacharparenright}{\kern0pt}{\isacharparenright}{\kern0pt}{\isacharparenright}{\kern0pt}{\isacharparenright}{\kern0pt}}%
}%
\SNIP{Hybrids-Paper-Statements:thm:satx-axEq-def-0}{%
\isakeywordONE{thm}\isamarkupfalse%
\ satx{\isacharunderscore}{\kern0pt}axEq{\isacharunderscore}{\kern0pt}def%
\isanewline%
}%
\SNIP{Hybrids-Paper-Statements:thm:satx-axEq-def-1}{%
\isa{\isaconst{satx{\isacharunderscore}{\kern0pt}axEq}\ {\isasymequiv}\ \isactrlbold A\ \isactrlbold {\isasymcdot}\ {\isacharparenleft}{\kern0pt}\isactrlbold {\isasymlambda}\isactrlbold A\ \isactrlbold {\isasymcdot}\ {\isacharparenleft}{\kern0pt}\isactrlbold {\isasymlambda}\isafree{sAll}\ {\isacharparenleft}{\kern0pt}\isactrlbold {\isasymlambda}\isaconst{kst{\isachardot}{\kern0pt}satx{\isacharunderscore}{\kern0pt}iff}\ {\isacharparenleft}{\kern0pt}\isaconst{kst{\isachardot}{\kern0pt}zsx{\isacharunderscore}{\kern0pt}Sat}\ {\isacharparenleft}{\kern0pt}\isaconst{rga{\isachardot}{\kern0pt}mkEqS}\ {\isacharparenleft}{\kern0pt}\isaconst{rga{\isachardot}{\kern0pt}zsx{\isacharunderscore}{\kern0pt}vc}\ {\isacharparenleft}{\kern0pt}\isaconst{trmVar}\ {\isadigit{2}}{\isacharparenright}{\kern0pt}{\isacharparenright}{\kern0pt}\ {\isacharparenleft}{\kern0pt}\isaconst{rga{\isachardot}{\kern0pt}zsx{\isacharunderscore}{\kern0pt}vc}\ {\isacharparenleft}{\kern0pt}\isaconst{trmVar}\ {\isadigit{1}}{\isacharparenright}{\kern0pt}{\isacharparenright}{\kern0pt}{\isacharparenright}{\kern0pt}\ \isactrlbold v\isactrlsub {\isadigit{0}}{\isacharparenright}{\kern0pt}\ {\isacharparenleft}{\kern0pt}\isafree{sEq}\ {\isacharparenleft}{\kern0pt}\isaconst{kfe{\isachardot}{\kern0pt}prj}\ {\isacharparenleft}{\kern0pt}\isaconst{trmVar}\ {\isadigit{2}}{\isacharparenright}{\kern0pt}\ \isactrlbold v\isactrlsub {\isadigit{0}}{\isacharparenright}{\kern0pt}\ {\isacharparenleft}{\kern0pt}\isaconst{kfe{\isachardot}{\kern0pt}prj}\ {\isacharparenleft}{\kern0pt}\isaconst{trmVar}\ {\isadigit{1}}{\isacharparenright}{\kern0pt}\ \isactrlbold v\isactrlsub {\isadigit{0}}{\isacharparenright}{\kern0pt}{\isacharparenright}{\kern0pt}{\isacharparenright}{\kern0pt}{\isacharparenright}{\kern0pt}{\isacharparenright}{\kern0pt}}%
}%
\SNIP{Hybrids-Paper-Statements:thm:satx-axTarski-def-0}{%
\isakeywordONE{thm}\isamarkupfalse%
\ satx{\isacharunderscore}{\kern0pt}axTarski{\isacharunderscore}{\kern0pt}def%
\isanewline%
}%
\SNIP{Hybrids-Paper-Statements:thm:satx-axTarski-def-1}{%
\isa{\isaconst{satx{\isacharunderscore}{\kern0pt}axTarski}\ {\isasymequiv}\ \isaconst{satx{\isacharunderscore}{\kern0pt}axIn}\ \isactrlbold {\isasymand}\ \isaconst{satx{\isacharunderscore}{\kern0pt}axEq}\ \isactrlbold {\isasymand}\ \isaconst{kst{\isachardot}{\kern0pt}satx{\isacharunderscore}{\kern0pt}axNeg}\ \isactrlbold {\isasymand}\ \isaconst{kst{\isachardot}{\kern0pt}satx{\isacharunderscore}{\kern0pt}axOr}\ \isactrlbold {\isasymand}\ \isaconst{kst{\isachardot}{\kern0pt}satx{\isacharunderscore}{\kern0pt}axAll}}%
}%
\SNIP{Hybrids-Paper-Statements:thm:gzfW-D-def-0}{%
\isakeywordONE{thm}\isamarkupfalse%
\ gzfW{\isacharunderscore}{\kern0pt}D{\isacharunderscore}{\kern0pt}def%
\isanewline%
}%
\SNIP{Hybrids-Paper-Statements:thm:gzfW-D-def-1}{%
\isa{\isaconst{gzfW{\isacharunderscore}{\kern0pt}D}\ \isavar{sS}\ \isavar{sEq}\ \isavar{sMem}\ \isavar{sAll}\ \isavar{W}\ \isavar{HS}\ \isavar{ent}\ \isavar{sEmp}\ \isavar{sPair}\ \isavar{sUni}\ \isavar{sPow}\ \isavar{sSep}\ \isavar{sRep}\ \isavar{sCh}\ \isavar{sOmg}\ \isavar{Dt}\ {\isasymequiv}\ \isaconst{gzfW{\isacharunderscore}{\kern0pt}minus}\ \isavar{sS}\ \isavar{sEq}\ \isavar{sMem}\ \isavar{sAll}\ \isavar{W}\ \isavar{HS}\ \isavar{ent}\ \isavar{sEmp}\ \isavar{sPair}\ \isavar{sUni}\ \isavar{sPow}\ \isavar{sSep}\ \isavar{sRep}\ \isavar{sCh}\ \isavar{sOmg}\ {\isasymand}\ \isaconst{gzfW{\isacharunderscore}{\kern0pt}D{\isacharunderscore}{\kern0pt}axioms}\ \isavar{sS}\ \isavar{sEq}\ \isavar{sMem}\ \isavar{sAll}\ \isavar{W}\ \isavar{ent}\ \isavar{Dt}}%
}%
\SNIP{Hybrids-Paper-Statements:thm:gzfW-D-axioms-def-0}{%
\isakeywordONE{thm}\isamarkupfalse%
\ gzfW{\isacharunderscore}{\kern0pt}D{\isacharunderscore}{\kern0pt}axioms{\isacharunderscore}{\kern0pt}def%
\isanewline%
}%
\SNIP{Hybrids-Paper-Statements:thm:gzfW-D-axioms-def-1}{%
\isa{\isaconst{gzfW{\isacharunderscore}{\kern0pt}D{\isacharunderscore}{\kern0pt}axioms}\ \isavar{sS}\ \isavar{sEq}\ \isavar{sMem}\ \isavar{sAll}\ \isavar{W}\ \isavar{ent}\ \isavar{Dt}\ {\isasymequiv}\ {\isasymforall}\isabound{{\isasymphi}}\ \isabound{n}\ \isabound{{\isasymDelta}}\ \isabound{{\isasymsigma}}{\isachardot}{\kern0pt}\ \isavar{Dt}\ \isabound{{\isasymphi}}\ {\isasymlongrightarrow}\ \isaconst{gset{\isacharunderscore}{\kern0pt}ops{\isachardot}{\kern0pt}pure{\isacharunderscore}{\kern0pt}fm}\ \isavar{sEq}\ \isavar{sMem}\ \isavar{sAll}\ \isabound{n}\ \isabound{{\isasymphi}}\ {\isasymlongrightarrow}\ \isaconst{wfcW}\ \isavar{W}\ \isabound{{\isasymDelta}}\ {\isasymlongrightarrow}\ {\isacharparenleft}{\kern0pt}{\isasymforall}\isabound{i}{\isacharless}{\kern0pt}\isabound{n}{\isachardot}{\kern0pt}\ \isavar{ent}\ \isabound{{\isasymDelta}}\ {\isacharparenleft}{\kern0pt}\isavar{sS}\ {\isacharparenleft}{\kern0pt}\isabound{{\isasymsigma}}\ \isabound{i}{\isacharparenright}{\kern0pt}{\isacharparenright}{\kern0pt}{\isacharparenright}{\kern0pt}\ {\isasymlongrightarrow}\ \isavar{ent}\ \isabound{{\isasymDelta}}\ {\isacharparenleft}{\kern0pt}\isaconst{rga{\isachardot}{\kern0pt}trmTypeBool}\ {\isacharparenleft}{\kern0pt}\isabound{{\isasymsigma}}\ {\isasymdownharpoonleft}\ \isabound{{\isasymphi}}{\isacharparenright}{\kern0pt}{\isacharparenright}{\kern0pt}}%
}%
\SNIP{Hybrids-Paper-Statements:thm:gz-fpmodel-def+1-0}{%
\isakeywordONE{thm}\isamarkupfalse%
\ gz{\isacharunderscore}{\kern0pt}fpmodel{\isacharunderscore}{\kern0pt}def%
\isanewline%
}%
\SNIP{Hybrids-Paper-Statements:thm:gz-fpmodel-def+1-1}{%
\isa{\isaconst{gz{\isacharunderscore}{\kern0pt}fpmodel}\ \isavar{mem}\ \isavar{memp}\ \isavar{mpair}\ \isavar{muni}\ \isavar{mpow}\ \isavar{mrep}\ \isavar{msep}\ \isavar{momg}\ \isavar{mch}\ \isavar{gzh}\ \isavar{gzv}\ {\isasymequiv}\ \isaconst{gz{\isacharunderscore}{\kern0pt}fpmodel{\isacharunderscore}{\kern0pt}core}\ \isavar{mem}\ \isavar{memp}\ \isavar{mpair}\ \isavar{muni}\ \isavar{mpow}\ \isavar{mrep}\ \isavar{msep}\ \isavar{momg}\ \isavar{mch}\ \isavar{gzh}\ \isavar{gzv}\ {\isasymand}\ \isaconst{zm{\isacharunderscore}{\kern0pt}inf}\ \isavar{mem}\ \isavar{memp}\ \isavar{mpair}\ \isavar{muni}\ \isavar{momg}}%
}%
\SNIP{Hybrids-Paper-Statements:thm:gzcm-model2-def+1-0}{%
\isakeywordONE{thm}\isamarkupfalse%
\ gzcm{\isacharunderscore}{\kern0pt}model{\isadigit{2}}{\isacharunderscore}{\kern0pt}def%
\isanewline%
}%
\SNIP{Hybrids-Paper-Statements:thm:gzcm-model2-def+1-1}{%
\isa{\isaconst{gzcm{\isacharunderscore}{\kern0pt}model{\isadigit{2}}}\ \isavar{mem}\ \isavar{memp}\ \isavar{mpair}\ \isavar{muni}\ \isavar{mpow}\ \isavar{mrep}\ \isavar{msep}\ \isavar{momg}\ \isavar{mch}\ \isavar{gzh}\ \isavar{gzv}\ \isavar{ClsS}\ \isavar{ClsR}\ {\isasymequiv}\ \isaconst{gzcm{\isacharunderscore}{\kern0pt}model{\isadigit{2}}{\isacharunderscore}{\kern0pt}core}\ \isavar{mem}\ \isavar{memp}\ \isavar{mpair}\ \isavar{muni}\ \isavar{mpow}\ \isavar{mrep}\ \isavar{msep}\ \isavar{momg}\ \isavar{mch}\ \isavar{gzh}\ \isavar{gzv}\ \isavar{ClsS}\ \isavar{ClsR}\ {\isasymand}\ \isaconst{zm{\isacharunderscore}{\kern0pt}inf}\ \isavar{mem}\ \isavar{memp}\ \isavar{mpair}\ \isavar{muni}\ \isavar{momg}}%
}%
\SNIP{Hybrids-Paper-Statements:thm:gzcm-model1-def-0}{%
\isakeywordONE{thm}\isamarkupfalse%
\ gzcm{\isacharunderscore}{\kern0pt}model{\isadigit{1}}{\isacharunderscore}{\kern0pt}def%
\isanewline%
}%
\SNIP{Hybrids-Paper-Statements:thm:gzcm-model1-def-1}{%
\isa{\isaconst{gzcm{\isacharunderscore}{\kern0pt}model{\isadigit{1}}}\ \isavar{mem}\ \isavar{memp}\ \isavar{mpair}\ \isavar{muni}\ \isavar{mpow}\ \isavar{mrep}\ \isavar{msep}\ \isavar{momg}\ \isavar{mch}\ \isavar{gzh}\ \isavar{gzv}\ \isavar{ClsS}\ \isavar{ClsR}\ \isavar{ClsE}\ {\isasymequiv}\ \isaconst{gzcm{\isacharunderscore}{\kern0pt}model{\isadigit{1}}{\isacharunderscore}{\kern0pt}core}\ \isavar{mem}\ \isavar{memp}\ \isavar{mpair}\ \isavar{muni}\ \isavar{mpow}\ \isavar{mrep}\ \isavar{msep}\ \isavar{momg}\ \isavar{mch}\ \isavar{gzh}\ \isavar{gzv}\ \isavar{ClsS}\ \isavar{ClsR}\ \isavar{ClsE}\ {\isasymand}\ \isaconst{zm{\isacharunderscore}{\kern0pt}inf}\ \isavar{mem}\ \isavar{memp}\ \isavar{mpair}\ \isavar{muni}\ \isavar{momg}}%
}%
\SNIP{Hybrids-Paper-Statements:thm:sat-gzf-tot-def-0}{%
\isakeywordONE{thm}\isamarkupfalse%
\ sat{\isacharunderscore}{\kern0pt}gzf{\isacharunderscore}{\kern0pt}tot{\isacharunderscore}{\kern0pt}def%
\isanewline%
}%
\SNIP{Hybrids-Paper-Statements:thm:sat-gzf-tot-def-1}{%
\isa{\isaconst{sat{\isacharunderscore}{\kern0pt}gzf{\isacharunderscore}{\kern0pt}tot}\ \isavar{gp}\ {\isasymequiv}\ \isaconst{sat{\isacharunderscore}{\kern0pt}gzf{\isacharunderscore}{\kern0pt}rec}\ \isavar{gp}\ {\isasymand}\ \isaconst{sat{\isacharunderscore}{\kern0pt}gzf{\isacharunderscore}{\kern0pt}tot{\isacharunderscore}{\kern0pt}axioms}\ \isavar{gp}}%
}%
\SNIP{Hybrids-Paper-Statements:thm:sat-gzf-tot-axioms-def-0}{%
\isakeywordONE{thm}\isamarkupfalse%
\ sat{\isacharunderscore}{\kern0pt}gzf{\isacharunderscore}{\kern0pt}tot{\isacharunderscore}{\kern0pt}axioms{\isacharunderscore}{\kern0pt}def%
\isanewline%
}%
\SNIP{Hybrids-Paper-Statements:thm:sat-gzf-tot-axioms-def-1}{%
\isa{\isaconst{sat{\isacharunderscore}{\kern0pt}gzf{\isacharunderscore}{\kern0pt}tot{\isacharunderscore}{\kern0pt}axioms}\ \isavar{gp}\ {\isasymequiv}\ \isaconst{PSati}\ {\isasymin}\ \isavar{gp}}%
}%
\SNIP{Hybrids-Paper-Statements:thm:gmk-host-def-0}{%
\isakeywordONE{thm}\isamarkupfalse%
\ gmk{\isacharunderscore}{\kern0pt}host{\isacharunderscore}{\kern0pt}def%
\isanewline%
}%
\SNIP{Hybrids-Paper-Statements:thm:gmk-host-def-1}{%
\isa{\isaconst{gmk{\isacharunderscore}{\kern0pt}host}\ \isavar{ent}\ \isavar{adm}\ {\isasymequiv}\ \isaconst{gcalc{\isacharunderscore}{\kern0pt}strip}\ \isavar{ent}\ {\isasymand}\ \isaconst{gmk{\isacharunderscore}{\kern0pt}host{\isacharunderscore}{\kern0pt}axioms}\ \isavar{ent}\ \isavar{adm}}%
}%
\SNIP{Hybrids-Paper-Statements:thm:gmk-host-axioms-def+1-0}{%
\isakeywordONE{thm}\isamarkupfalse%
\ gmk{\isacharunderscore}{\kern0pt}host{\isacharunderscore}{\kern0pt}axioms{\isacharunderscore}{\kern0pt}def%
\isanewline%
}%
\SNIP{Hybrids-Paper-Statements:thm:gmk-host-axioms-def+1-1}{%
\isa{\isaconst{gmk{\isacharunderscore}{\kern0pt}host{\isacharunderscore}{\kern0pt}axioms}\ \isavar{ent}\ \isavar{adm}\ {\isasymequiv}\ {\isacharparenleft}{\kern0pt}{\isasymforall}\isabound{{\isasymsigma}}\ \isabound{X}{\isachardot}{\kern0pt}\ \isavar{adm}\ {\isacharparenleft}{\kern0pt}\isaconst{gms{\isacharunderscore}{\kern0pt}subT}\ \isabound{{\isasymsigma}}\ \isabound{X}{\isacharparenright}{\kern0pt}\ {\isacharequal}{\kern0pt}\ \isavar{adm}\ \isabound{X}{\isacharparenright}{\kern0pt}\ {\isasymand}\ {\isacharparenleft}{\kern0pt}{\isasymforall}\isabound{X}\ \isabound{{\isasymGamma}}\ \isabound{{\isasymrho}}\ \isabound{x}\ \isabound{x{\isacharprime}{\kern0pt}}\ \isabound{w}\ \isabound{{\isasymtau}}{\isachardot}{\kern0pt}\ \isavar{adm}\ \isabound{X}\ {\isasymlongrightarrow}\ \isaconst{rga{\isachardot}{\kern0pt}wfc}\ \isabound{{\isasymGamma}}\ {\isasymlongrightarrow}\ {\isacharparenleft}{\kern0pt}{\isasymforall}\isabound{e}{\isasymin}\isaconst{set}\ \isabound{{\isasymrho}}{\isachardot}{\kern0pt}\ \isavar{ent}\ \isabound{{\isasymGamma}}\ {\isacharparenleft}{\kern0pt}\isaconst{rga{\isachardot}{\kern0pt}trmNat}\ \isabound{e}{\isacharparenright}{\kern0pt}{\isacharparenright}{\kern0pt}\ {\isasymlongrightarrow}\ \isavar{ent}\ \isabound{{\isasymGamma}}\ {\isacharparenleft}{\kern0pt}\isaconst{rga{\isachardot}{\kern0pt}trmNat}\ \isabound{x}{\isacharparenright}{\kern0pt}\ {\isasymlongrightarrow}\ \isavar{ent}\ \isabound{{\isasymGamma}}\ {\isacharparenleft}{\kern0pt}\isaconst{rga{\isachardot}{\kern0pt}trmNat}\ \isabound{x{\isacharprime}{\kern0pt}}{\isacharparenright}{\kern0pt}\ {\isasymlongrightarrow}\ \isavar{ent}\ \isabound{{\isasymGamma}}\ {\isacharparenleft}{\kern0pt}\isaconst{rga{\isachardot}{\kern0pt}trmNat}\ \isabound{w}{\isacharparenright}{\kern0pt}\ {\isasymlongrightarrow}\ \isavar{ent}\ \isabound{{\isasymGamma}}\ {\isacharparenleft}{\kern0pt}\isaconst{rga{\isachardot}{\kern0pt}trmTypeBool}\ {\isacharparenleft}{\kern0pt}\isaconst{rga{\isachardot}{\kern0pt}gmk{\isacharunderscore}{\kern0pt}hyp}\ \isabound{X}\ \isabound{{\isasymtau}}\ \isabound{{\isasymrho}}\ \isabound{x}\ \isabound{x{\isacharprime}{\kern0pt}}\ \isabound{w}{\isacharparenright}{\kern0pt}{\isacharparenright}{\kern0pt}{\isacharparenright}{\kern0pt}}%
}%
\SNIP{Hybrids-Paper-Statements:thm:gma-host-def+1-0}{%
\isakeywordONE{thm}\isamarkupfalse%
\ gma{\isacharunderscore}{\kern0pt}host{\isacharunderscore}{\kern0pt}def%
\isanewline%
}%
\SNIP{Hybrids-Paper-Statements:thm:gma-host-def+1-1}{%
\isa{\isaconst{gma{\isacharunderscore}{\kern0pt}host}\ \isavar{ent}\ {\isasymequiv}\ \isaconst{gcalc{\isacharunderscore}{\kern0pt}strip}\ \isavar{ent}\ {\isasymand}\ \isaconst{gcalc{\isacharunderscore}{\kern0pt}ati}\ \isavar{ent}}%
}%
\SNIP{Hybrids-Paper-Statements:thm:gma-omhost-def-0}{%
\isakeywordONE{thm}\isamarkupfalse%
\ gma{\isacharunderscore}{\kern0pt}omhost{\isacharunderscore}{\kern0pt}def%
\isanewline%
}%
\SNIP{Hybrids-Paper-Statements:thm:gma-omhost-def-1}{%
\isa{\isaconst{gma{\isacharunderscore}{\kern0pt}omhost}\ \isavar{ent}\ {\isasymequiv}\ \isaconst{gma{\isacharunderscore}{\kern0pt}host}\ \isavar{ent}\ {\isasymand}\ \isaconst{gma{\isacharunderscore}{\kern0pt}omhost{\isacharunderscore}{\kern0pt}axioms}\ \isavar{ent}}%
}%
\SNIP{Hybrids-Paper-Statements:thm:gma-omhost-axioms-def+1-0}{%
\isakeywordONE{thm}\isamarkupfalse%
\ gma{\isacharunderscore}{\kern0pt}omhost{\isacharunderscore}{\kern0pt}axioms{\isacharunderscore}{\kern0pt}def%
\isanewline%
}%
\SNIP{Hybrids-Paper-Statements:thm:gma-omhost-axioms-def+1-1}{%
\isa{\isaconst{gma{\isacharunderscore}{\kern0pt}omhost{\isacharunderscore}{\kern0pt}axioms}\ \isavar{ent}\ {\isasymequiv}\ {\isasymforall}\isabound{c}{\isachardot}{\kern0pt}\ \isavar{ent}\ {\isasymemptyset}\ \isabound{c}\ {\isasymlongrightarrow}\ \isaconst{rga{\isachardot}{\kern0pt}omv}\ \isabound{c}\ {\isasymlbrace}\isaconst{True}{\isasymrbrace}}%
}%
\SNIP{Hybrids-Paper-Statements:thm:gcalc-def-0}{%
\isakeywordONE{thm}\isamarkupfalse%
\ gcalc{\isacharunderscore}{\kern0pt}def%
\isanewline%
}%
\SNIP{Hybrids-Paper-Statements:thm:gcalc-def-1}{%
\isa{\isaconst{gcalc}\ \isavar{ent}\ {\isasymequiv}\ {\isacharparenleft}{\kern0pt}{\isacharparenleft}{\kern0pt}{\isacharparenleft}{\kern0pt}{\isacharparenleft}{\kern0pt}{\isacharparenleft}{\kern0pt}{\isasymforall}\isabound{{\isasymGamma}}\ \isabound{c}{\isachardot}{\kern0pt}\ \isavar{ent}\ \isabound{{\isasymGamma}}\ \isabound{c}\ {\isasymlongrightarrow}\ \isaconst{rga{\isachardot}{\kern0pt}wft}\ \isabound{c}{\isacharparenright}{\kern0pt}\ {\isasymand}\ {\isacharparenleft}{\kern0pt}{\isasymforall}\isabound{{\isasymGamma}}\ \isabound{c}\ \isabound{s}\ \isabound{v}{\isachardot}{\kern0pt}\ \isavar{ent}\ \isabound{{\isasymGamma}}\ \isabound{c}\ {\isasymlongrightarrow}\ \isaconst{rga{\isachardot}{\kern0pt}wfc}\ \isabound{{\isasymGamma}}\ {\isasymlongrightarrow}\ \isaconst{rga{\isachardot}{\kern0pt}wft}\ \isabound{s}\ {\isasymlongrightarrow}\ \isavar{ent}\ {\isacharparenleft}{\kern0pt}{\isacharbrackleft}{\kern0pt}\isabound{v}{\isasymZpinj}\isabound{s}{\isacharbrackright}{\kern0pt}\isabound{{\isasymGamma}}{\isacharparenright}{\kern0pt}\ {\isacharparenleft}{\kern0pt}{\isacharbrackleft}{\kern0pt}\isabound{v}{\isasymZpinj}\isabound{s}{\isacharbrackright}{\kern0pt}\isabound{c}{\isacharparenright}{\kern0pt}{\isacharparenright}{\kern0pt}{\isacharparenright}{\kern0pt}\ {\isasymand}\ {\isacharparenleft}{\kern0pt}{\isasymforall}\isabound{c}\ \isabound{{\isasymGamma}}{\isachardot}{\kern0pt}\ \isaconst{rga{\isachardot}{\kern0pt}wft}\ \isabound{c}\ {\isasymlongrightarrow}\ \isavar{ent}\ {\isacharparenleft}{\kern0pt}\isabound{c}\ {\isasymtriangleright}\ \isabound{{\isasymGamma}}{\isacharparenright}{\kern0pt}\ \isabound{c}{\isacharparenright}{\kern0pt}\ {\isasymand}\ {\isacharparenleft}{\kern0pt}{\isasymforall}\isabound{{\isasymGamma}}\ \isabound{c}\ \isabound{a}{\isachardot}{\kern0pt}\ \isavar{ent}\ \isabound{{\isasymGamma}}\ \isabound{c}\ {\isasymlongrightarrow}\ \isavar{ent}\ {\isacharparenleft}{\kern0pt}\isabound{a}\ {\isasymtriangleright}\ \isabound{{\isasymGamma}}{\isacharparenright}{\kern0pt}\ \isabound{c}{\isacharparenright}{\kern0pt}\ {\isasymand}\ {\isacharparenleft}{\kern0pt}{\isasymforall}\isabound{{\isasymGamma}}\ \isabound{a}\ \isabound{c}{\isachardot}{\kern0pt}\ \isavar{ent}\ \isabound{{\isasymGamma}}\ \isabound{a}\ {\isasymlongrightarrow}\ \isavar{ent}\ {\isacharparenleft}{\kern0pt}\isabound{a}\ {\isasymtriangleright}\ \isabound{{\isasymGamma}}{\isacharparenright}{\kern0pt}\ \isabound{c}\ {\isasymlongrightarrow}\ \isavar{ent}\ \isabound{{\isasymGamma}}\ \isabound{c}{\isacharparenright}{\kern0pt}{\isacharparenright}{\kern0pt}\ {\isasymand}\ {\isacharparenleft}{\kern0pt}{\isacharparenleft}{\kern0pt}{\isasymforall}\isabound{{\isasymGamma}}\ \isabound{a}{\isachardot}{\kern0pt}\ \isavar{ent}\ \isabound{{\isasymGamma}}\ \isabound{a}\ {\isasymlongrightarrow}\ \isavar{ent}\ \isabound{{\isasymGamma}}\ {\isacharparenleft}{\kern0pt}\isaconst{rga{\isachardot}{\kern0pt}trmEq}\ \isabound{a}\ {\isacharparenleft}{\kern0pt}\isaconst{rga{\isachardot}{\kern0pt}trm{\isacharunderscore}{\kern0pt}num}\ {\isadigit{1}}{\isacharparenright}{\kern0pt}{\isacharparenright}{\kern0pt}{\isacharparenright}{\kern0pt}\ {\isasymand}\ {\isacharparenleft}{\kern0pt}{\isasymforall}\isabound{{\isasymGamma}}\ \isabound{a}{\isachardot}{\kern0pt}\ \isavar{ent}\ \isabound{{\isasymGamma}}\ {\isacharparenleft}{\kern0pt}\isaconst{rga{\isachardot}{\kern0pt}trmEq}\ \isabound{a}\ {\isacharparenleft}{\kern0pt}\isaconst{rga{\isachardot}{\kern0pt}trm{\isacharunderscore}{\kern0pt}num}\ {\isadigit{1}}{\isacharparenright}{\kern0pt}{\isacharparenright}{\kern0pt}\ {\isasymlongrightarrow}\ \isavar{ent}\ \isabound{{\isasymGamma}}\ \isabound{a}{\isacharparenright}{\kern0pt}{\isacharparenright}{\kern0pt}\ {\isasymand}\ {\isacharparenleft}{\kern0pt}{\isasymforall}\isabound{{\isasymGamma}}\ \isabound{a}{\isachardot}{\kern0pt}\ \isavar{ent}\ \isabound{{\isasymGamma}}\ {\isacharparenleft}{\kern0pt}\isaconst{rga{\isachardot}{\kern0pt}trmNeg}\ \isabound{a}{\isacharparenright}{\kern0pt}\ {\isasymlongrightarrow}\ \isavar{ent}\ \isabound{{\isasymGamma}}\ {\isacharparenleft}{\kern0pt}\isaconst{rga{\isachardot}{\kern0pt}trmEq}\ \isabound{a}\ {\isacharparenleft}{\kern0pt}\isaconst{rga{\isachardot}{\kern0pt}trm{\isacharunderscore}{\kern0pt}num}\ {\isadigit{0}}{\isacharparenright}{\kern0pt}{\isacharparenright}{\kern0pt}{\isacharparenright}{\kern0pt}\ {\isasymand}\ {\isacharparenleft}{\kern0pt}{\isasymforall}\isabound{{\isasymGamma}}\ \isabound{a}{\isachardot}{\kern0pt}\ \isavar{ent}\ \isabound{{\isasymGamma}}\ {\isacharparenleft}{\kern0pt}\isaconst{rga{\isachardot}{\kern0pt}trmEq}\ \isabound{a}\ {\isacharparenleft}{\kern0pt}\isaconst{rga{\isachardot}{\kern0pt}trm{\isacharunderscore}{\kern0pt}num}\ {\isadigit{0}}{\isacharparenright}{\kern0pt}{\isacharparenright}{\kern0pt}\ {\isasymlongrightarrow}\ \isavar{ent}\ \isabound{{\isasymGamma}}\ {\isacharparenleft}{\kern0pt}\isaconst{rga{\isachardot}{\kern0pt}trmNeg}\ \isabound{a}{\isacharparenright}{\kern0pt}{\isacharparenright}{\kern0pt}\ {\isasymand}\ {\isacharparenleft}{\kern0pt}{\isasymforall}\isabound{{\isasymGamma}}\ \isabound{a}\ \isabound{c}{\isachardot}{\kern0pt}\ \isavar{ent}\ \isabound{{\isasymGamma}}\ {\isacharparenleft}{\kern0pt}\isaconst{rga{\isachardot}{\kern0pt}trmNeg}\ \isabound{a}{\isacharparenright}{\kern0pt}\ {\isasymlongrightarrow}\ \isavar{ent}\ \isabound{{\isasymGamma}}\ \isabound{a}\ {\isasymlongrightarrow}\ \isaconst{rga{\isachardot}{\kern0pt}wft}\ \isabound{c}\ {\isasymlongrightarrow}\ \isavar{ent}\ \isabound{{\isasymGamma}}\ \isabound{c}{\isacharparenright}{\kern0pt}{\isacharparenright}{\kern0pt}\ {\isasymand}\ {\isacharparenleft}{\kern0pt}{\isacharparenleft}{\kern0pt}{\isacharparenleft}{\kern0pt}{\isasymforall}\isabound{{\isasymGamma}}\ \isabound{a}{\isachardot}{\kern0pt}\ \isavar{ent}\ \isabound{{\isasymGamma}}\ \isabound{a}\ {\isasymlongrightarrow}\ \isavar{ent}\ \isabound{{\isasymGamma}}\ {\isacharparenleft}{\kern0pt}\isaconst{rga{\isachardot}{\kern0pt}trmNeg}\ {\isacharparenleft}{\kern0pt}\isaconst{rga{\isachardot}{\kern0pt}trmNeg}\ \isabound{a}{\isacharparenright}{\kern0pt}{\isacharparenright}{\kern0pt}{\isacharparenright}{\kern0pt}\ {\isasymand}\ {\isacharparenleft}{\kern0pt}{\isasymforall}\isabound{{\isasymGamma}}\ \isabound{a}{\isachardot}{\kern0pt}\ \isavar{ent}\ \isabound{{\isasymGamma}}\ {\isacharparenleft}{\kern0pt}\isaconst{rga{\isachardot}{\kern0pt}trmNeg}\ {\isacharparenleft}{\kern0pt}\isaconst{rga{\isachardot}{\kern0pt}trmNeg}\ \isabound{a}{\isacharparenright}{\kern0pt}{\isacharparenright}{\kern0pt}\ {\isasymlongrightarrow}\ \isavar{ent}\ \isabound{{\isasymGamma}}\ \isabound{a}{\isacharparenright}{\kern0pt}{\isacharparenright}{\kern0pt}\ {\isasymand}\ {\isacharparenleft}{\kern0pt}{\isasymforall}\isabound{{\isasymGamma}}\ \isabound{a}\ \isabound{b}{\isachardot}{\kern0pt}\ \isavar{ent}\ \isabound{{\isasymGamma}}\ \isabound{a}\ {\isasymlongrightarrow}\ \isaconst{rga{\isachardot}{\kern0pt}wft}\ \isabound{b}\ {\isasymlongrightarrow}\ \isavar{ent}\ \isabound{{\isasymGamma}}\ {\isacharparenleft}{\kern0pt}\isaconst{rga{\isachardot}{\kern0pt}trmOr}\ \isabound{a}\ \isabound{b}{\isacharparenright}{\kern0pt}{\isacharparenright}{\kern0pt}\ {\isasymand}\ {\isacharparenleft}{\kern0pt}{\isasymforall}\isabound{{\isasymGamma}}\ \isabound{b}\ \isabound{a}{\isachardot}{\kern0pt}\ \isavar{ent}\ \isabound{{\isasymGamma}}\ \isabound{b}\ {\isasymlongrightarrow}\ \isaconst{rga{\isachardot}{\kern0pt}wft}\ \isabound{a}\ {\isasymlongrightarrow}\ \isavar{ent}\ \isabound{{\isasymGamma}}\ {\isacharparenleft}{\kern0pt}\isaconst{rga{\isachardot}{\kern0pt}trmOr}\ \isabound{a}\ \isabound{b}{\isacharparenright}{\kern0pt}{\isacharparenright}{\kern0pt}\ {\isasymand}\ {\isacharparenleft}{\kern0pt}{\isasymforall}\isabound{{\isasymGamma}}\ \isabound{a}\ \isabound{b}{\isachardot}{\kern0pt}\ \isavar{ent}\ \isabound{{\isasymGamma}}\ {\isacharparenleft}{\kern0pt}\isaconst{rga{\isachardot}{\kern0pt}trmNeg}\ \isabound{a}{\isacharparenright}{\kern0pt}\ {\isasymlongrightarrow}\ \isavar{ent}\ \isabound{{\isasymGamma}}\ {\isacharparenleft}{\kern0pt}\isaconst{rga{\isachardot}{\kern0pt}trmNeg}\ \isabound{b}{\isacharparenright}{\kern0pt}\ {\isasymlongrightarrow}\ \isavar{ent}\ \isabound{{\isasymGamma}}\ {\isacharparenleft}{\kern0pt}\isaconst{rga{\isachardot}{\kern0pt}trmNeg}\ {\isacharparenleft}{\kern0pt}\isaconst{rga{\isachardot}{\kern0pt}trmOr}\ \isabound{a}\ \isabound{b}{\isacharparenright}{\kern0pt}{\isacharparenright}{\kern0pt}{\isacharparenright}{\kern0pt}{\isacharparenright}{\kern0pt}\ {\isasymand}\ {\isacharparenleft}{\kern0pt}{\isacharparenleft}{\kern0pt}{\isasymforall}\isabound{{\isasymGamma}}\ \isabound{a}\ \isabound{b}\ \isabound{c}{\isachardot}{\kern0pt}\ \isavar{ent}\ \isabound{{\isasymGamma}}\ {\isacharparenleft}{\kern0pt}\isaconst{rga{\isachardot}{\kern0pt}trmOr}\ \isabound{a}\ \isabound{b}{\isacharparenright}{\kern0pt}\ {\isasymlongrightarrow}\ \isavar{ent}\ {\isacharparenleft}{\kern0pt}\isabound{a}\ {\isasymtriangleright}\ \isabound{{\isasymGamma}}{\isacharparenright}{\kern0pt}\ \isabound{c}\ {\isasymlongrightarrow}\ \isavar{ent}\ {\isacharparenleft}{\kern0pt}\isabound{b}\ {\isasymtriangleright}\ \isabound{{\isasymGamma}}{\isacharparenright}{\kern0pt}\ \isabound{c}\ {\isasymlongrightarrow}\ \isavar{ent}\ \isabound{{\isasymGamma}}\ \isabound{c}{\isacharparenright}{\kern0pt}\ {\isasymand}\ {\isacharparenleft}{\kern0pt}{\isasymforall}\isabound{{\isasymGamma}}\ \isabound{a}\ \isabound{b}{\isachardot}{\kern0pt}\ \isavar{ent}\ \isabound{{\isasymGamma}}\ {\isacharparenleft}{\kern0pt}\isaconst{rga{\isachardot}{\kern0pt}trmNeg}\ {\isacharparenleft}{\kern0pt}\isaconst{rga{\isachardot}{\kern0pt}trmOr}\ \isabound{a}\ \isabound{b}{\isacharparenright}{\kern0pt}{\isacharparenright}{\kern0pt}\ {\isasymlongrightarrow}\ \isavar{ent}\ \isabound{{\isasymGamma}}\ {\isacharparenleft}{\kern0pt}\isaconst{rga{\isachardot}{\kern0pt}trmNeg}\ \isabound{a}{\isacharparenright}{\kern0pt}{\isacharparenright}{\kern0pt}\ {\isasymand}\ {\isacharparenleft}{\kern0pt}{\isasymforall}\isabound{{\isasymGamma}}\ \isabound{a}\ \isabound{b}{\isachardot}{\kern0pt}\ \isavar{ent}\ \isabound{{\isasymGamma}}\ {\isacharparenleft}{\kern0pt}\isaconst{rga{\isachardot}{\kern0pt}trmNeg}\ {\isacharparenleft}{\kern0pt}\isaconst{rga{\isachardot}{\kern0pt}trmOr}\ \isabound{a}\ \isabound{b}{\isacharparenright}{\kern0pt}{\isacharparenright}{\kern0pt}\ {\isasymlongrightarrow}\ \isavar{ent}\ \isabound{{\isasymGamma}}\ {\isacharparenleft}{\kern0pt}\isaconst{rga{\isachardot}{\kern0pt}trmNeg}\ \isabound{b}{\isacharparenright}{\kern0pt}{\isacharparenright}{\kern0pt}{\isacharparenright}{\kern0pt}\ {\isasymand}\ {\isacharparenleft}{\kern0pt}{\isasymforall}\isabound{{\isasymGamma}}\ \isabound{a}{\isachardot}{\kern0pt}\ \isavar{ent}\ \isabound{{\isasymGamma}}\ {\isacharparenleft}{\kern0pt}\isaconst{rga{\isachardot}{\kern0pt}trmNat}\ \isabound{a}{\isacharparenright}{\kern0pt}\ {\isasymlongrightarrow}\ \isavar{ent}\ \isabound{{\isasymGamma}}\ {\isacharparenleft}{\kern0pt}\isaconst{rga{\isachardot}{\kern0pt}trmEq}\ \isabound{a}\ \isabound{a}{\isacharparenright}{\kern0pt}{\isacharparenright}{\kern0pt}\ {\isasymand}\ {\isacharparenleft}{\kern0pt}{\isasymforall}\isabound{{\isasymGamma}}\ \isabound{a}{\isachardot}{\kern0pt}\ \isavar{ent}\ \isabound{{\isasymGamma}}\ {\isacharparenleft}{\kern0pt}\isaconst{rga{\isachardot}{\kern0pt}trmEq}\ \isabound{a}\ \isabound{a}{\isacharparenright}{\kern0pt}\ {\isasymlongrightarrow}\ \isavar{ent}\ \isabound{{\isasymGamma}}\ {\isacharparenleft}{\kern0pt}\isaconst{rga{\isachardot}{\kern0pt}trmNat}\ \isabound{a}{\isacharparenright}{\kern0pt}{\isacharparenright}{\kern0pt}\ {\isasymand}\ {\isacharparenleft}{\kern0pt}{\isasymforall}\isabound{{\isasymGamma}}\ \isabound{a}\ \isabound{b}{\isachardot}{\kern0pt}\ \isavar{ent}\ \isabound{{\isasymGamma}}\ {\isacharparenleft}{\kern0pt}\isaconst{rga{\isachardot}{\kern0pt}trmEq}\ \isabound{a}\ \isabound{b}{\isacharparenright}{\kern0pt}\ {\isasymlongrightarrow}\ \isavar{ent}\ \isabound{{\isasymGamma}}\ {\isacharparenleft}{\kern0pt}\isaconst{rga{\isachardot}{\kern0pt}trmEq}\ \isabound{b}\ \isabound{a}{\isacharparenright}{\kern0pt}{\isacharparenright}{\kern0pt}{\isacharparenright}{\kern0pt}\ {\isasymand}\ {\isacharparenleft}{\kern0pt}{\isacharparenleft}{\kern0pt}{\isacharparenleft}{\kern0pt}{\isacharparenleft}{\kern0pt}{\isasymforall}\isabound{{\isasymGamma}}\ \isabound{a}\ \isabound{b}\ \isabound{i}\ \isabound{p}{\isachardot}{\kern0pt}\ \isavar{ent}\ \isabound{{\isasymGamma}}\ {\isacharparenleft}{\kern0pt}\isaconst{rga{\isachardot}{\kern0pt}trmEq}\ \isabound{a}\ \isabound{b}{\isacharparenright}{\kern0pt}\ {\isasymlongrightarrow}\ \isavar{ent}\ \isabound{{\isasymGamma}}\ {\isacharparenleft}{\kern0pt}{\isacharbrackleft}{\kern0pt}\isabound{i}{\isasymZpinj}\isabound{a}{\isacharbrackright}{\kern0pt}\isabound{p}{\isacharparenright}{\kern0pt}\ {\isasymlongrightarrow}\ \isaconst{rga{\isachardot}{\kern0pt}wft}\ \isabound{p}\ {\isasymlongrightarrow}\ \isavar{ent}\ \isabound{{\isasymGamma}}\ {\isacharparenleft}{\kern0pt}{\isacharbrackleft}{\kern0pt}\isabound{i}{\isasymZpinj}\isabound{b}{\isacharbrackright}{\kern0pt}\isabound{p}{\isacharparenright}{\kern0pt}{\isacharparenright}{\kern0pt}\ {\isasymand}\ {\isacharparenleft}{\kern0pt}{\isasymforall}\isabound{{\isasymGamma}}\ \isabound{a}\ \isabound{b}{\isachardot}{\kern0pt}\ \isavar{ent}\ \isabound{{\isasymGamma}}\ {\isacharparenleft}{\kern0pt}\isaconst{rga{\isachardot}{\kern0pt}trmNe}\ \isabound{a}\ \isabound{b}{\isacharparenright}{\kern0pt}\ {\isasymlongrightarrow}\ \isavar{ent}\ \isabound{{\isasymGamma}}\ {\isacharparenleft}{\kern0pt}\isaconst{rga{\isachardot}{\kern0pt}trmNe}\ \isabound{b}\ \isabound{a}{\isacharparenright}{\kern0pt}{\isacharparenright}{\kern0pt}{\isacharparenright}{\kern0pt}\ {\isasymand}\ {\isacharparenleft}{\kern0pt}{\isasymforall}\isabound{{\isasymGamma}}\ \isabound{a}\ \isabound{b}{\isachardot}{\kern0pt}\ \isavar{ent}\ \isabound{{\isasymGamma}}\ {\isacharparenleft}{\kern0pt}\isaconst{rga{\isachardot}{\kern0pt}trmNat}\ \isabound{a}{\isacharparenright}{\kern0pt}\ {\isasymlongrightarrow}\ \isavar{ent}\ \isabound{{\isasymGamma}}\ {\isacharparenleft}{\kern0pt}\isaconst{rga{\isachardot}{\kern0pt}trmNat}\ \isabound{b}{\isacharparenright}{\kern0pt}\ {\isasymlongrightarrow}\ \isavar{ent}\ \isabound{{\isasymGamma}}\ {\isacharparenleft}{\kern0pt}\isaconst{rga{\isachardot}{\kern0pt}trmTypeBool}\ {\isacharparenleft}{\kern0pt}\isaconst{rga{\isachardot}{\kern0pt}trmEq}\ \isabound{a}\ \isabound{b}{\isacharparenright}{\kern0pt}{\isacharparenright}{\kern0pt}{\isacharparenright}{\kern0pt}\ {\isasymand}\ {\isacharparenleft}{\kern0pt}{\isasymforall}\isabound{{\isasymGamma}}\ \isabound{a}\ \isabound{b}{\isachardot}{\kern0pt}\ \isavar{ent}\ \isabound{{\isasymGamma}}\ {\isacharparenleft}{\kern0pt}\isaconst{rga{\isachardot}{\kern0pt}trmTypeBool}\ {\isacharparenleft}{\kern0pt}\isaconst{rga{\isachardot}{\kern0pt}trmEq}\ \isabound{a}\ \isabound{b}{\isacharparenright}{\kern0pt}{\isacharparenright}{\kern0pt}\ {\isasymlongrightarrow}\ \isavar{ent}\ \isabound{{\isasymGamma}}\ {\isacharparenleft}{\kern0pt}\isaconst{rga{\isachardot}{\kern0pt}trmAnd}\ {\isacharparenleft}{\kern0pt}\isaconst{rga{\isachardot}{\kern0pt}trmNat}\ \isabound{a}{\isacharparenright}{\kern0pt}\ {\isacharparenleft}{\kern0pt}\isaconst{rga{\isachardot}{\kern0pt}trmNat}\ \isabound{b}{\isacharparenright}{\kern0pt}{\isacharparenright}{\kern0pt}{\isacharparenright}{\kern0pt}\ {\isasymand}\ {\isacharparenleft}{\kern0pt}{\isasymforall}\isabound{{\isasymGamma}}{\isachardot}{\kern0pt}\ \isavar{ent}\ \isabound{{\isasymGamma}}\ {\isacharparenleft}{\kern0pt}\isaconst{rga{\isachardot}{\kern0pt}trmNat}\ \isaconst{rga{\isachardot}{\kern0pt}trm{\isadigit{0}}}{\isacharparenright}{\kern0pt}{\isacharparenright}{\kern0pt}{\isacharparenright}{\kern0pt}\ {\isasymand}\ {\isacharparenleft}{\kern0pt}{\isacharparenleft}{\kern0pt}{\isasymforall}\isabound{{\isasymGamma}}\ \isabound{a}{\isachardot}{\kern0pt}\ \isavar{ent}\ \isabound{{\isasymGamma}}\ {\isacharparenleft}{\kern0pt}\isaconst{rga{\isachardot}{\kern0pt}trmNat}\ \isabound{a}{\isacharparenright}{\kern0pt}\ {\isasymlongrightarrow}\ \isavar{ent}\ \isabound{{\isasymGamma}}\ {\isacharparenleft}{\kern0pt}\isaconst{rga{\isachardot}{\kern0pt}trmNe}\ {\isacharparenleft}{\kern0pt}\isaconst{rga{\isachardot}{\kern0pt}trmSuc}\ \isabound{a}{\isacharparenright}{\kern0pt}\ \isaconst{rga{\isachardot}{\kern0pt}trm{\isadigit{0}}}{\isacharparenright}{\kern0pt}{\isacharparenright}{\kern0pt}\ {\isasymand}\ {\isacharparenleft}{\kern0pt}{\isasymforall}\isabound{{\isasymGamma}}\ \isabound{a}\ \isabound{b}{\isachardot}{\kern0pt}\ \isavar{ent}\ \isabound{{\isasymGamma}}\ {\isacharparenleft}{\kern0pt}\isaconst{rga{\isachardot}{\kern0pt}trmNe}\ \isabound{a}\ \isabound{b}{\isacharparenright}{\kern0pt}\ {\isasymlongrightarrow}\ \isavar{ent}\ \isabound{{\isasymGamma}}\ {\isacharparenleft}{\kern0pt}\isaconst{rga{\isachardot}{\kern0pt}trmNe}\ {\isacharparenleft}{\kern0pt}\isaconst{rga{\isachardot}{\kern0pt}trmSuc}\ \isabound{a}{\isacharparenright}{\kern0pt}\ {\isacharparenleft}{\kern0pt}\isaconst{rga{\isachardot}{\kern0pt}trmSuc}\ \isabound{b}{\isacharparenright}{\kern0pt}{\isacharparenright}{\kern0pt}{\isacharparenright}{\kern0pt}\ {\isasymand}\ {\isacharparenleft}{\kern0pt}{\isasymforall}\isabound{{\isasymGamma}}\ \isabound{a}{\isachardot}{\kern0pt}\ \isavar{ent}\ \isabound{{\isasymGamma}}\ {\isacharparenleft}{\kern0pt}\isaconst{rga{\isachardot}{\kern0pt}trmNat}\ \isabound{a}{\isacharparenright}{\kern0pt}\ {\isasymlongrightarrow}\ \isavar{ent}\ \isabound{{\isasymGamma}}\ {\isacharparenleft}{\kern0pt}\isaconst{rga{\isachardot}{\kern0pt}trmNat}\ {\isacharparenleft}{\kern0pt}\isaconst{rga{\isachardot}{\kern0pt}trmSuc}\ \isabound{a}{\isacharparenright}{\kern0pt}{\isacharparenright}{\kern0pt}{\isacharparenright}{\kern0pt}{\isacharparenright}{\kern0pt}\ {\isasymand}\ {\isacharparenleft}{\kern0pt}{\isasymforall}\isabound{{\isasymGamma}}\ \isabound{a}\ \isabound{b}{\isachardot}{\kern0pt}\ \isavar{ent}\ \isabound{{\isasymGamma}}\ {\isacharparenleft}{\kern0pt}\isaconst{rga{\isachardot}{\kern0pt}trmEq}\ {\isacharparenleft}{\kern0pt}\isaconst{rga{\isachardot}{\kern0pt}trmSuc}\ \isabound{a}{\isacharparenright}{\kern0pt}\ {\isacharparenleft}{\kern0pt}\isaconst{rga{\isachardot}{\kern0pt}trmSuc}\ \isabound{b}{\isacharparenright}{\kern0pt}{\isacharparenright}{\kern0pt}\ {\isasymlongrightarrow}\ \isavar{ent}\ \isabound{{\isasymGamma}}\ {\isacharparenleft}{\kern0pt}\isaconst{rga{\isachardot}{\kern0pt}trmEq}\ \isabound{a}\ \isabound{b}{\isacharparenright}{\kern0pt}{\isacharparenright}{\kern0pt}\ {\isasymand}\ {\isacharparenleft}{\kern0pt}{\isasymforall}\isabound{{\isasymGamma}}\ \isabound{a}\ \isabound{b}{\isachardot}{\kern0pt}\ \isavar{ent}\ \isabound{{\isasymGamma}}\ {\isacharparenleft}{\kern0pt}\isaconst{rga{\isachardot}{\kern0pt}trmNe}\ {\isacharparenleft}{\kern0pt}\isaconst{rga{\isachardot}{\kern0pt}trmSuc}\ \isabound{a}{\isacharparenright}{\kern0pt}\ {\isacharparenleft}{\kern0pt}\isaconst{rga{\isachardot}{\kern0pt}trmSuc}\ \isabound{b}{\isacharparenright}{\kern0pt}{\isacharparenright}{\kern0pt}\ {\isasymlongrightarrow}\ \isavar{ent}\ \isabound{{\isasymGamma}}\ {\isacharparenleft}{\kern0pt}\isaconst{rga{\isachardot}{\kern0pt}trmNe}\ \isabound{a}\ \isabound{b}{\isacharparenright}{\kern0pt}{\isacharparenright}{\kern0pt}\ {\isasymand}\ {\isacharparenleft}{\kern0pt}{\isasymforall}\isabound{{\isasymGamma}}\ \isabound{a}{\isachardot}{\kern0pt}\ \isavar{ent}\ \isabound{{\isasymGamma}}\ {\isacharparenleft}{\kern0pt}\isaconst{rga{\isachardot}{\kern0pt}trmNat}\ {\isacharparenleft}{\kern0pt}\isaconst{rga{\isachardot}{\kern0pt}trmSuc}\ \isabound{a}{\isacharparenright}{\kern0pt}{\isacharparenright}{\kern0pt}\ {\isasymlongrightarrow}\ \isavar{ent}\ \isabound{{\isasymGamma}}\ {\isacharparenleft}{\kern0pt}\isaconst{rga{\isachardot}{\kern0pt}trmNat}\ \isabound{a}{\isacharparenright}{\kern0pt}{\isacharparenright}{\kern0pt}{\isacharparenright}{\kern0pt}\ {\isasymand}\ {\isacharparenleft}{\kern0pt}{\isacharparenleft}{\kern0pt}{\isacharparenleft}{\kern0pt}{\isasymforall}\isabound{{\isasymGamma}}\ \isabound{i}\ \isabound{c}\ \isabound{a}{\isachardot}{\kern0pt}\ \isavar{ent}\ \isabound{{\isasymGamma}}\ {\isacharparenleft}{\kern0pt}{\isacharbrackleft}{\kern0pt}\isabound{i}{\isasymZpinj}\isaconst{rga{\isachardot}{\kern0pt}trm{\isadigit{0}}}{\isacharbrackright}{\kern0pt}\isabound{c}{\isacharparenright}{\kern0pt}\ {\isasymlongrightarrow}\ \isavar{ent}\ {\isacharparenleft}{\kern0pt}\isaconst{rga{\isachardot}{\kern0pt}trmNat}\ {\isacharparenleft}{\kern0pt}\isaconst{trmVar}\ \isabound{i}{\isacharparenright}{\kern0pt}\ {\isasymtriangleright}\ \isabound{c}\ {\isasymtriangleright}\ \isabound{{\isasymGamma}}{\isacharparenright}{\kern0pt}\ {\isacharparenleft}{\kern0pt}{\isacharbrackleft}{\kern0pt}\isabound{i}{\isasymZpinj}\isaconst{rga{\isachardot}{\kern0pt}trmSuc}\ {\isacharparenleft}{\kern0pt}\isaconst{trmVar}\ \isabound{i}{\isacharparenright}{\kern0pt}{\isacharbrackright}{\kern0pt}\isabound{c}{\isacharparenright}{\kern0pt}\ {\isasymlongrightarrow}\ \isavar{ent}\ \isabound{{\isasymGamma}}\ {\isacharparenleft}{\kern0pt}\isaconst{rga{\isachardot}{\kern0pt}trmNat}\ \isabound{a}{\isacharparenright}{\kern0pt}\ {\isasymlongrightarrow}\ \isaconst{rga{\isachardot}{\kern0pt}wft}\ \isabound{c}\ {\isasymlongrightarrow}\ {\isasymnot}\ \isaconst{free}\ \isabound{i}\ \isabound{{\isasymGamma}}\ {\isasymlongrightarrow}\ \isavar{ent}\ \isabound{{\isasymGamma}}\ {\isacharparenleft}{\kern0pt}{\isacharbrackleft}{\kern0pt}\isabound{i}{\isasymZpinj}\isabound{a}{\isacharbrackright}{\kern0pt}\isabound{c}{\isacharparenright}{\kern0pt}{\isacharparenright}{\kern0pt}\ {\isasymand}\ {\isacharparenleft}{\kern0pt}{\isasymforall}\isabound{{\isasymGamma}}\ \isabound{p}{\isachardot}{\kern0pt}\ \isavar{ent}\ \isabound{{\isasymGamma}}\ {\isacharparenleft}{\kern0pt}\isaconst{rga{\isachardot}{\kern0pt}trmNat}\ \isaconst{rga{\isachardot}{\kern0pt}trmBot}{\isacharparenright}{\kern0pt}\ {\isasymlongrightarrow}\ \isaconst{rga{\isachardot}{\kern0pt}wft}\ \isabound{p}\ {\isasymlongrightarrow}\ \isavar{ent}\ \isabound{{\isasymGamma}}\ \isabound{p}{\isacharparenright}{\kern0pt}{\isacharparenright}{\kern0pt}\ {\isasymand}\ {\isacharparenleft}{\kern0pt}{\isasymforall}\isabound{{\isasymGamma}}\ \isabound{c{\isacharprime}{\kern0pt}}\ \isabound{c}{\isachardot}{\kern0pt}\ \isavar{ent}\ \isabound{{\isasymGamma}}\ \isabound{c{\isacharprime}{\kern0pt}}\ {\isasymlongrightarrow}\ \isaconst{rga{\isachardot}{\kern0pt}hstep}\ \isabound{c}\ \isabound{c{\isacharprime}{\kern0pt}}\ {\isasymlongrightarrow}\ \isavar{ent}\ \isabound{{\isasymGamma}}\ \isabound{c}{\isacharparenright}{\kern0pt}\ {\isasymand}\ {\isacharparenleft}{\kern0pt}{\isasymforall}\isabound{{\isasymGamma}}\ \isabound{c}\ \isabound{c{\isacharprime}{\kern0pt}}{\isachardot}{\kern0pt}\ \isavar{ent}\ \isabound{{\isasymGamma}}\ \isabound{c}\ {\isasymlongrightarrow}\ \isaconst{rga{\isachardot}{\kern0pt}hstep}\ \isabound{c}\ \isabound{c{\isacharprime}{\kern0pt}}\ {\isasymlongrightarrow}\ \isavar{ent}\ \isabound{{\isasymGamma}}\ \isabound{c{\isacharprime}{\kern0pt}}{\isacharparenright}{\kern0pt}\ {\isasymand}\ {\isacharparenleft}{\kern0pt}{\isasymforall}\isabound{{\isasymGamma}}\ \isabound{c{\isacharprime}{\kern0pt}}\ \isabound{c}{\isachardot}{\kern0pt}\ \isavar{ent}\ \isabound{{\isasymGamma}}\ {\isacharparenleft}{\kern0pt}\isaconst{rga{\isachardot}{\kern0pt}trmNat}\ \isabound{c{\isacharprime}{\kern0pt}}{\isacharparenright}{\kern0pt}\ {\isasymlongrightarrow}\ \isaconst{rga{\isachardot}{\kern0pt}hstep}\ \isabound{c}\ \isabound{c{\isacharprime}{\kern0pt}}\ {\isasymlongrightarrow}\ \isavar{ent}\ \isabound{{\isasymGamma}}\ {\isacharparenleft}{\kern0pt}\isaconst{rga{\isachardot}{\kern0pt}trmEq}\ \isabound{c}\ \isabound{c{\isacharprime}{\kern0pt}}{\isacharparenright}{\kern0pt}{\isacharparenright}{\kern0pt}{\isacharparenright}{\kern0pt}\ {\isasymand}\ {\isacharparenleft}{\kern0pt}{\isacharparenleft}{\kern0pt}{\isasymforall}\isabound{{\isasymGamma}}\ \isabound{c}\ \isabound{c{\isacharprime}{\kern0pt}}{\isachardot}{\kern0pt}\ \isavar{ent}\ \isabound{{\isasymGamma}}\ {\isacharparenleft}{\kern0pt}\isaconst{rga{\isachardot}{\kern0pt}trmNeg}\ \isabound{c}{\isacharparenright}{\kern0pt}\ {\isasymlongrightarrow}\ \isaconst{rga{\isachardot}{\kern0pt}hstep}\ \isabound{c}\ \isabound{c{\isacharprime}{\kern0pt}}\ {\isasymlongrightarrow}\ \isavar{ent}\ \isabound{{\isasymGamma}}\ {\isacharparenleft}{\kern0pt}\isaconst{rga{\isachardot}{\kern0pt}trmNeg}\ \isabound{c{\isacharprime}{\kern0pt}}{\isacharparenright}{\kern0pt}{\isacharparenright}{\kern0pt}\ {\isasymand}\ {\isacharparenleft}{\kern0pt}{\isasymforall}\isabound{{\isasymGamma}}\ \isabound{m}\ \isabound{h}\ \isabound{g}{\isachardot}{\kern0pt}\ \isavar{ent}\ \isabound{{\isasymGamma}}\ {\isacharparenleft}{\kern0pt}\isaconst{rga{\isachardot}{\kern0pt}trmNat}\ \isabound{m}{\isacharparenright}{\kern0pt}\ {\isasymlongrightarrow}\ \isavar{ent}\ \isabound{{\isasymGamma}}\ {\isacharparenleft}{\kern0pt}\isaconst{rga{\isachardot}{\kern0pt}trmNat}\ {\isacharparenleft}{\kern0pt}\isaconst{rga{\isachardot}{\kern0pt}trmApp}\ {\isacharparenleft}{\kern0pt}\isaconst{rga{\isachardot}{\kern0pt}trmApp}\ \isabound{h}\ \isabound{m}{\isacharparenright}{\kern0pt}\ {\isacharparenleft}{\kern0pt}\isaconst{rga{\isachardot}{\kern0pt}trmApp}\ {\isacharparenleft}{\kern0pt}\isaconst{rga{\isachardot}{\kern0pt}trmApp}\ {\isacharparenleft}{\kern0pt}\isaconst{rga{\isachardot}{\kern0pt}trmApp}\ \isactrlbold R\ \isabound{g}{\isacharparenright}{\kern0pt}\ \isabound{h}{\isacharparenright}{\kern0pt}\ \isabound{m}{\isacharparenright}{\kern0pt}{\isacharparenright}{\kern0pt}{\isacharparenright}{\kern0pt}\ {\isasymlongrightarrow}\ \isaconst{rga{\isachardot}{\kern0pt}wft}\ \isabound{g}\ {\isasymlongrightarrow}\ \isavar{ent}\ \isabound{{\isasymGamma}}\ {\isacharparenleft}{\kern0pt}\isaconst{rga{\isachardot}{\kern0pt}trmEq}\ {\isacharparenleft}{\kern0pt}\isaconst{rga{\isachardot}{\kern0pt}trmApp}\ {\isacharparenleft}{\kern0pt}\isaconst{rga{\isachardot}{\kern0pt}trmApp}\ {\isacharparenleft}{\kern0pt}\isaconst{rga{\isachardot}{\kern0pt}trmApp}\ \isactrlbold R\ \isabound{g}{\isacharparenright}{\kern0pt}\ \isabound{h}{\isacharparenright}{\kern0pt}\ {\isacharparenleft}{\kern0pt}\isaconst{rga{\isachardot}{\kern0pt}trmSuc}\ \isabound{m}{\isacharparenright}{\kern0pt}{\isacharparenright}{\kern0pt}\ {\isacharparenleft}{\kern0pt}\isaconst{rga{\isachardot}{\kern0pt}trmApp}\ {\isacharparenleft}{\kern0pt}\isaconst{rga{\isachardot}{\kern0pt}trmApp}\ \isabound{h}\ \isabound{m}{\isacharparenright}{\kern0pt}\ {\isacharparenleft}{\kern0pt}\isaconst{rga{\isachardot}{\kern0pt}trmApp}\ {\isacharparenleft}{\kern0pt}\isaconst{rga{\isachardot}{\kern0pt}trmApp}\ {\isacharparenleft}{\kern0pt}\isaconst{rga{\isachardot}{\kern0pt}trmApp}\ \isactrlbold R\ \isabound{g}{\isacharparenright}{\kern0pt}\ \isabound{h}{\isacharparenright}{\kern0pt}\ \isabound{m}{\isacharparenright}{\kern0pt}{\isacharparenright}{\kern0pt}{\isacharparenright}{\kern0pt}{\isacharparenright}{\kern0pt}\ {\isasymand}\ {\isacharparenleft}{\kern0pt}{\isasymforall}\isabound{{\isasymGamma}}\ \isabound{f}{\isachardot}{\kern0pt}\ \isavar{ent}\ {\isacharparenleft}{\kern0pt}\isaconst{rga{\isachardot}{\kern0pt}trmNat}\ \isactrlbold v\isactrlsub {\isadigit{0}}\ {\isasymtriangleright}\ {\isasymupharpoonleft}\isabound{{\isasymGamma}}{\isacharparenright}{\kern0pt}\ {\isacharparenleft}{\kern0pt}\isaconst{rga{\isachardot}{\kern0pt}trmApp}\ {\isacharparenleft}{\kern0pt}{\isasymupharpoonleft}\isabound{f}{\isacharparenright}{\kern0pt}\ \isactrlbold v\isactrlsub {\isadigit{0}}{\isacharparenright}{\kern0pt}\ {\isasymlongrightarrow}\ \isavar{ent}\ \isabound{{\isasymGamma}}\ {\isacharparenleft}{\kern0pt}\isaconst{rga{\isachardot}{\kern0pt}trmApp}\ \isactrlbold A\ \isabound{f}{\isacharparenright}{\kern0pt}{\isacharparenright}{\kern0pt}{\isacharparenright}{\kern0pt}\ {\isasymand}\ {\isacharparenleft}{\kern0pt}{\isasymforall}\isabound{{\isasymGamma}}\ \isabound{f}\ \isabound{a}{\isachardot}{\kern0pt}\ \isavar{ent}\ \isabound{{\isasymGamma}}\ {\isacharparenleft}{\kern0pt}\isaconst{rga{\isachardot}{\kern0pt}trmApp}\ \isactrlbold A\ \isabound{f}{\isacharparenright}{\kern0pt}\ {\isasymlongrightarrow}\ \isavar{ent}\ \isabound{{\isasymGamma}}\ {\isacharparenleft}{\kern0pt}\isaconst{rga{\isachardot}{\kern0pt}trmNat}\ \isabound{a}{\isacharparenright}{\kern0pt}\ {\isasymlongrightarrow}\ \isavar{ent}\ \isabound{{\isasymGamma}}\ {\isacharparenleft}{\kern0pt}\isaconst{rga{\isachardot}{\kern0pt}trmApp}\ \isabound{f}\ \isabound{a}{\isacharparenright}{\kern0pt}{\isacharparenright}{\kern0pt}\ {\isasymand}\ {\isacharparenleft}{\kern0pt}{\isasymforall}\isabound{{\isasymGamma}}\ \isabound{f}\ \isabound{a}{\isachardot}{\kern0pt}\ \isavar{ent}\ \isabound{{\isasymGamma}}\ {\isacharparenleft}{\kern0pt}\isaconst{rga{\isachardot}{\kern0pt}trmNeg}\ {\isacharparenleft}{\kern0pt}\isaconst{rga{\isachardot}{\kern0pt}trmApp}\ \isabound{f}\ \isabound{a}{\isacharparenright}{\kern0pt}{\isacharparenright}{\kern0pt}\ {\isasymlongrightarrow}\ \isavar{ent}\ \isabound{{\isasymGamma}}\ {\isacharparenleft}{\kern0pt}\isaconst{rga{\isachardot}{\kern0pt}trmNat}\ \isabound{a}{\isacharparenright}{\kern0pt}\ {\isasymlongrightarrow}\ \isavar{ent}\ \isabound{{\isasymGamma}}\ {\isacharparenleft}{\kern0pt}\isaconst{rga{\isachardot}{\kern0pt}trmNeg}\ {\isacharparenleft}{\kern0pt}\isaconst{rga{\isachardot}{\kern0pt}trmApp}\ \isactrlbold A\ \isabound{f}{\isacharparenright}{\kern0pt}{\isacharparenright}{\kern0pt}{\isacharparenright}{\kern0pt}\ {\isasymand}\ {\isacharparenleft}{\kern0pt}{\isasymforall}\isabound{{\isasymGamma}}\ \isabound{f}\ \isabound{c}{\isachardot}{\kern0pt}\ \isavar{ent}\ \isabound{{\isasymGamma}}\ {\isacharparenleft}{\kern0pt}\isaconst{rga{\isachardot}{\kern0pt}trmNeg}\ {\isacharparenleft}{\kern0pt}\isaconst{rga{\isachardot}{\kern0pt}trmApp}\ \isactrlbold A\ \isabound{f}{\isacharparenright}{\kern0pt}{\isacharparenright}{\kern0pt}\ {\isasymlongrightarrow}\ \isavar{ent}\ {\isacharparenleft}{\kern0pt}\isaconst{rga{\isachardot}{\kern0pt}trmNat}\ \isactrlbold v\isactrlsub {\isadigit{0}}\ {\isasymtriangleright}\ \isaconst{rga{\isachardot}{\kern0pt}trmNeg}\ {\isacharparenleft}{\kern0pt}\isaconst{rga{\isachardot}{\kern0pt}trmApp}\ {\isacharparenleft}{\kern0pt}{\isasymupharpoonleft}\isabound{f}{\isacharparenright}{\kern0pt}\ \isactrlbold v\isactrlsub {\isadigit{0}}{\isacharparenright}{\kern0pt}\ {\isasymtriangleright}\ {\isasymupharpoonleft}\isabound{{\isasymGamma}}{\isacharparenright}{\kern0pt}\ {\isacharparenleft}{\kern0pt}{\isasymupharpoonleft}\isabound{c}{\isacharparenright}{\kern0pt}\ {\isasymlongrightarrow}\ \isavar{ent}\ \isabound{{\isasymGamma}}\ \isabound{c}{\isacharparenright}{\kern0pt}}%
}%
\SNIP{Hybrids-Paper-Statements:thm:gpg-rimp-def-0}{%
\isakeywordONE{thm}\isamarkupfalse%
\ gpg{\isacharunderscore}{\kern0pt}rimp{\isacharunderscore}{\kern0pt}def%
\isanewline%
}%
\SNIP{Hybrids-Paper-Statements:thm:gpg-rimp-def-1}{%
\isa{\isaconst{gpg{\isacharunderscore}{\kern0pt}rimp}\ \isavar{ent}\ \isavar{imp{\isadigit{2}}{\isachardot}{\kern0pt}{\isadigit{0}}}\ {\isasymequiv}\ \isaconst{gpg{\isacharunderscore}{\kern0pt}rimp{\isacharunderscore}{\kern0pt}core}\ \isavar{ent}\ \isavar{imp{\isadigit{2}}{\isachardot}{\kern0pt}{\isadigit{0}}}\ {\isasymand}\ \isaconst{gpg{\isacharunderscore}{\kern0pt}rimp{\isacharunderscore}{\kern0pt}axioms}\ \isavar{ent}\ \isavar{imp{\isadigit{2}}{\isachardot}{\kern0pt}{\isadigit{0}}}}%
}%
\SNIP{Hybrids-Paper-Statements:thm:gpg-rimp-axioms-def+1-0}{%
\isakeywordONE{thm}\isamarkupfalse%
\ gpg{\isacharunderscore}{\kern0pt}rimp{\isacharunderscore}{\kern0pt}axioms{\isacharunderscore}{\kern0pt}def%
\isanewline%
}%
\SNIP{Hybrids-Paper-Statements:thm:gpg-rimp-axioms-def+1-1}{%
\isa{\isaconst{gpg{\isacharunderscore}{\kern0pt}rimp{\isacharunderscore}{\kern0pt}axioms}\ \isavar{ent}\ \isavar{imp{\isadigit{2}}{\isachardot}{\kern0pt}{\isadigit{0}}}\ {\isasymequiv}\ {\isasymforall}\isabound{a}\ \isabound{{\isasymGamma}}\ \isabound{b}{\isachardot}{\kern0pt}\ \isaconst{rga{\isachardot}{\kern0pt}wft}\ \isabound{a}\ {\isasymlongrightarrow}\ \isavar{ent}\ {\isacharparenleft}{\kern0pt}\isabound{a}\ {\isasymtriangleright}\ \isabound{{\isasymGamma}}{\isacharparenright}{\kern0pt}\ \isabound{b}\ {\isasymlongrightarrow}\ \isavar{ent}\ \isabound{{\isasymGamma}}\ {\isacharparenleft}{\kern0pt}\isavar{imp{\isadigit{2}}{\isachardot}{\kern0pt}{\isadigit{0}}}\ \isabound{a}\ \isabound{b}{\isacharparenright}{\kern0pt}}%
}%
\SNIP{Hybrids-Paper-Statements:thm:gml-pib-def-0}{%
\isakeywordONE{thm}\isamarkupfalse%
\ gml{\isacharunderscore}{\kern0pt}pib{\isacharunderscore}{\kern0pt}def%
\isanewline%
}%
\SNIP{Hybrids-Paper-Statements:thm:gml-pib-def-1}{%
\isa{\isaconst{gml{\isacharunderscore}{\kern0pt}pib}\ \isavar{sS}\ \isavar{sEq}\ \isavar{sMem}\ \isavar{sAll}\ \isavar{W}\ \isavar{HS}\ \isavar{ent}\ \isavar{sEmp}\ \isavar{sPair}\ \isavar{sUni}\ \isavar{sPow}\ \isavar{sSep}\ \isavar{sRep}\ {\isasymequiv}\ {\isacharparenleft}{\kern0pt}{\isacharparenleft}{\kern0pt}\isaconst{gsetW{\isacharunderscore}{\kern0pt}ext}\ \isavar{sS}\ \isavar{sEq}\ \isavar{sMem}\ \isavar{sAll}\ \isavar{W}\ \isavar{HS}\ \isavar{ent}\ {\isasymand}\ \isaconst{gsetW{\isacharunderscore}{\kern0pt}empty}\ \isavar{sS}\ \isavar{sEq}\ \isavar{sMem}\ \isavar{sAll}\ \isavar{W}\ \isavar{HS}\ \isavar{ent}\ \isavar{sEmp}{\isacharparenright}{\kern0pt}\ {\isasymand}\ \isaconst{gsetW{\isacharunderscore}{\kern0pt}pair}\ \isavar{sS}\ \isavar{sEq}\ \isavar{sMem}\ \isavar{sAll}\ \isavar{W}\ \isavar{HS}\ \isavar{ent}\ \isavar{sPair}\ {\isasymand}\ \isaconst{gsetW{\isacharunderscore}{\kern0pt}union}\ \isavar{sS}\ \isavar{sEq}\ \isavar{sMem}\ \isavar{sAll}\ \isavar{W}\ \isavar{HS}\ \isavar{ent}\ \isavar{sUni}{\isacharparenright}{\kern0pt}\ {\isasymand}\ {\isacharparenleft}{\kern0pt}\isaconst{gsetW{\isacharunderscore}{\kern0pt}pow}\ \isavar{sS}\ \isavar{sEq}\ \isavar{sMem}\ \isavar{sAll}\ \isavar{W}\ \isavar{HS}\ \isavar{ent}\ \isavar{sPow}\ {\isasymand}\ \isaconst{gsetW{\isacharunderscore}{\kern0pt}sep}\ \isavar{sS}\ \isavar{sEq}\ \isavar{sMem}\ \isavar{sAll}\ \isavar{W}\ \isavar{HS}\ \isavar{ent}\ \isavar{sSep}{\isacharparenright}{\kern0pt}\ {\isasymand}\ \isaconst{gsetW{\isacharunderscore}{\kern0pt}rep}\ \isavar{sS}\ \isavar{sEq}\ \isavar{sMem}\ \isavar{sAll}\ \isavar{W}\ \isavar{HS}\ \isavar{ent}\ \isavar{sRep}\ {\isasymand}\ \isaconst{gsetW{\isacharunderscore}{\kern0pt}bati}\ \isavar{sS}\ \isavar{sEq}\ \isavar{sMem}\ \isavar{sAll}\ \isavar{W}\ \isavar{HS}\ \isavar{ent}\ {\isasymand}\ \isaconst{gsetW{\isacharunderscore}{\kern0pt}conv}\ \isavar{sS}\ \isavar{sEq}\ \isavar{sMem}\ \isavar{sAll}\ \isavar{W}\ \isavar{HS}\ \isavar{ent}}%
}%
\SNIP{Hybrids-Paper-Statements:thm:gml-nat-def-0}{%
\isakeywordONE{thm}\isamarkupfalse%
\ gml{\isacharunderscore}{\kern0pt}nat{\isacharunderscore}{\kern0pt}def%
\isanewline%
}%
\SNIP{Hybrids-Paper-Statements:thm:gml-nat-def-1}{%
\isa{\isaconst{gml{\isacharunderscore}{\kern0pt}nat}\ \isavar{sS}\ \isavar{sEq}\ \isavar{sMem}\ \isavar{sAll}\ \isavar{W}\ \isavar{HS}\ \isavar{ent}\ \isavar{sEmp}\ \isavar{sPair}\ \isavar{sUni}\ \isavar{sPow}\ \isavar{sSep}\ \isavar{sRep}\ \isavar{sOmg}\ {\isasymequiv}\ \isaconst{gml{\isacharunderscore}{\kern0pt}pib}\ \isavar{sS}\ \isavar{sEq}\ \isavar{sMem}\ \isavar{sAll}\ \isavar{W}\ \isavar{HS}\ \isavar{ent}\ \isavar{sEmp}\ \isavar{sPair}\ \isavar{sUni}\ \isavar{sPow}\ \isavar{sSep}\ \isavar{sRep}\ {\isasymand}\ \isaconst{gsetW{\isacharunderscore}{\kern0pt}inf}\ \isavar{sS}\ \isavar{sEq}\ \isavar{sMem}\ \isavar{sAll}\ \isavar{W}\ \isavar{HS}\ \isavar{ent}\ \isavar{sEmp}\ \isavar{sPair}\ \isavar{sUni}\ \isavar{sOmg}}%
}%
\SNIP{Hybrids-Paper-Statements:thm:sri-host0-def-0}{%
\isakeywordONE{thm}\isamarkupfalse%
\ sri{\isacharunderscore}{\kern0pt}host{\isadigit{0}}{\isacharunderscore}{\kern0pt}def%
\isanewline%
}%
\SNIP{Hybrids-Paper-Statements:thm:sri-host0-def-1}{%
\isa{\isaconst{sri{\isacharunderscore}{\kern0pt}host{\isadigit{0}}}\ \isavar{slt}\ \isavar{sR}\ \isavar{E}\ \isavar{ar}\ \isavar{lv}\ \isavar{ante}\ \isavar{X}\ {\isasymequiv}\ \isaconst{sri{\isacharunderscore}{\kern0pt}host}\ \isavar{slt}\ \isavar{sR}\ \isavar{E}\ \isavar{ar}\ \isavar{lv}\ \isavar{ante}\ \isavar{X}}%
}%
\SNIP{Hybrids-Paper-Statements:thm:sri-host-def-0}{%
\isakeywordONE{thm}\isamarkupfalse%
\ sri{\isacharunderscore}{\kern0pt}host{\isacharunderscore}{\kern0pt}def%
\isanewline%
}%
\SNIP{Hybrids-Paper-Statements:thm:sri-host-def-1}{%
\isa{\isaconst{sri{\isacharunderscore}{\kern0pt}host}\ \isavar{slt}\ \isavar{sR}\ \isavar{E}\ \isavar{ar}\ \isavar{lv}\ \isavar{ante}\ \isavar{X}\ {\isasymequiv}\ \isaconst{sri{\isacharunderscore}{\kern0pt}tab}\ \isavar{slt}\ \isavar{sR}\ \isavar{E}\ \isavar{ar}\ \isavar{lv}\ \isavar{ante}\ {\isasymand}\ \isaconst{sri{\isacharunderscore}{\kern0pt}host{\isacharunderscore}{\kern0pt}axioms}\ \isavar{E}\ \isavar{X}}%
}%
\SNIP{Hybrids-Paper-Statements:thm:sri-host-axioms-def-0}{%
\isakeywordONE{thm}\isamarkupfalse%
\ sri{\isacharunderscore}{\kern0pt}host{\isacharunderscore}{\kern0pt}axioms{\isacharunderscore}{\kern0pt}def%
\isanewline%
}%
\SNIP{Hybrids-Paper-Statements:thm:sri-host-axioms-def-1}{%
\isa{\isaconst{sri{\isacharunderscore}{\kern0pt}host{\isacharunderscore}{\kern0pt}axioms}\ \isavar{E}\ \isavar{X}\ {\isasymequiv}\ {\isacharparenleft}{\kern0pt}{\isasymforall}\isabound{P}\ \isabound{P{\isacharprime}{\kern0pt}}\ \isabound{{\isasymGamma}}\ \isabound{c}{\isachardot}{\kern0pt}\ \isaconst{set}\ \isabound{P}\ {\isasymsubseteq}\ \isaconst{set}\ \isabound{P{\isacharprime}{\kern0pt}}\ {\isasymlongrightarrow}\ \isavar{X}\ \isabound{P}\ \isabound{{\isasymGamma}}\ \isabound{c}\ {\isasymlongrightarrow}\ \isavar{X}\ \isabound{P{\isacharprime}{\kern0pt}}\ \isabound{{\isasymGamma}}\ \isabound{c}{\isacharparenright}{\kern0pt}\ {\isasymand}\ {\isacharparenleft}{\kern0pt}{\isasymforall}\isabound{P}\ \isabound{{\isasymGamma}}\ \isabound{c}{\isachardot}{\kern0pt}\ {\isacharparenleft}{\kern0pt}{\isasymforall}\isabound{{\isasymGamma}{\isacharprime}{\kern0pt}}\ \isabound{c{\isacharprime}{\kern0pt}}{\isachardot}{\kern0pt}\ \isabound{P}\ {\isasymC}{\isasymlbrakk}\isabound{{\isasymGamma}{\isacharprime}{\kern0pt}}\ {\isasymturnstile}\ \isabound{c{\isacharprime}{\kern0pt}}{\isasymrbrakk}\ {\isasymlongrightarrow}\ \isaconst{rga{\isachardot}{\kern0pt}wftx}\ \isavar{E}\ \isabound{c{\isacharprime}{\kern0pt}}{\isacharparenright}{\kern0pt}\ {\isasymlongrightarrow}\ \isavar{X}\ \isabound{P}\ \isabound{{\isasymGamma}}\ \isabound{c}\ {\isasymlongrightarrow}\ \isaconst{rga{\isachardot}{\kern0pt}wftx}\ \isavar{E}\ \isabound{c}{\isacharparenright}{\kern0pt}}%
}%
\SNIP{Hybrids-Paper-Statements:thm:sri-sound-def-0}{%
\isakeywordONE{thm}\isamarkupfalse%
\ sri{\isacharunderscore}{\kern0pt}sound{\isacharunderscore}{\kern0pt}def%
\isanewline%
}%
\SNIP{Hybrids-Paper-Statements:thm:sri-sound-def-1}{%
\isa{\isaconst{sri{\isacharunderscore}{\kern0pt}sound}\ \isavar{slt}\ \isavar{sR}\ \isavar{E}\ \isavar{ar}\ \isavar{lv}\ \isavar{ante}\ \isavar{X}\ {\isasymequiv}\ \isaconst{sri{\isacharunderscore}{\kern0pt}hostv{\isadigit{0}}}\ \isavar{slt}\ \isavar{sR}\ \isavar{E}\ \isavar{ar}\ \isavar{lv}\ \isavar{ante}\ \isavar{X}\ {\isasymand}\ \isaconst{sri{\isacharunderscore}{\kern0pt}sound{\isacharunderscore}{\kern0pt}axioms}\ \isavar{slt}\ \isavar{E}\ \isavar{ar}\ \isavar{lv}\ \isavar{ante}\ \isavar{X}}%
}%
\SNIP{Hybrids-Paper-Statements:thm:sri-sound-axioms-def+1-0}{%
\isakeywordONE{thm}\isamarkupfalse%
\ sri{\isacharunderscore}{\kern0pt}sound{\isacharunderscore}{\kern0pt}axioms{\isacharunderscore}{\kern0pt}def%
\isanewline%
}%
\SNIP{Hybrids-Paper-Statements:thm:sri-sound-axioms-def+1-1}{%
\isa{\isaconst{sri{\isacharunderscore}{\kern0pt}sound{\isacharunderscore}{\kern0pt}axioms}\ \isavar{slt}\ \isavar{E}\ \isavar{ar}\ \isavar{lv}\ \isavar{ante}\ \isavar{X}\ {\isasymequiv}\ {\isasymforall}\isabound{P}\ \isabound{H}\ \isabound{c}{\isachardot}{\kern0pt}\ \isavar{X}\ \isabound{P}\ \isabound{H}\ \isabound{c}\ {\isasymlongrightarrow}\ \isaconst{prf{\isacharunderscore}{\kern0pt}derives{\isachardot}{\kern0pt}valid}\ {\isacharparenleft}{\kern0pt}\isaconst{sri{\isacharunderscore}{\kern0pt}host{\isachardot}{\kern0pt}sri{\isacharunderscore}{\kern0pt}derives}\ \isavar{E}\ \isavar{ar}\ \isavar{ante}\ \isavar{X}\ {\isacharparenleft}{\kern0pt}{\isasymlambda}{\isacharunderscore}{\kern0pt}\ {\isacharunderscore}{\kern0pt}{\isachardot}{\kern0pt}\ {\isacharbrackleft}{\kern0pt}{\isacharbrackright}{\kern0pt}{\isacharparenright}{\kern0pt}{\isacharparenright}{\kern0pt}\ \isabound{P}\ {\isasymlongrightarrow}\ {\isacharparenleft}{\kern0pt}{\isasymforall}\isabound{H{\isacharprime}{\kern0pt}}\ \isabound{c{\isacharprime}{\kern0pt}}{\isachardot}{\kern0pt}\ \isabound{P}\ {\isasymC}{\isasymlbrakk}\isabound{H{\isacharprime}{\kern0pt}}\ {\isasymturnstile}\ \isabound{c{\isacharprime}{\kern0pt}}{\isasymrbrakk}\ {\isasymlongrightarrow}\ \isaconst{wfcW}\ {\isacharparenleft}{\kern0pt}\isaconst{rga{\isachardot}{\kern0pt}wftx}\ \isavar{E}{\isacharparenright}{\kern0pt}\ \isabound{H{\isacharprime}{\kern0pt}}\ {\isasymlongrightarrow}\ \isaconst{sri{\isacharunderscore}{\kern0pt}host{\isachardot}{\kern0pt}sri{\isacharunderscore}{\kern0pt}owsjt}\ \isavar{slt}\ \isavar{E}\ \isavar{ar}\ \isavar{lv}\ \isavar{ante}\ \isavar{X}\ {\isacharparenleft}{\kern0pt}{\isasymlambda}{\isacharunderscore}{\kern0pt}\ {\isacharunderscore}{\kern0pt}{\isachardot}{\kern0pt}\ {\isacharbrackleft}{\kern0pt}{\isacharbrackright}{\kern0pt}{\isacharparenright}{\kern0pt}\ \isabound{H{\isacharprime}{\kern0pt}}\ \isabound{c{\isacharprime}{\kern0pt}}{\isacharparenright}{\kern0pt}\ {\isasymlongrightarrow}\ \isaconst{wfcW}\ {\isacharparenleft}{\kern0pt}\isaconst{rga{\isachardot}{\kern0pt}wftx}\ \isavar{E}{\isacharparenright}{\kern0pt}\ \isabound{H}\ {\isasymlongrightarrow}\ \isaconst{sri{\isacharunderscore}{\kern0pt}host{\isachardot}{\kern0pt}sri{\isacharunderscore}{\kern0pt}owsjt}\ \isavar{slt}\ \isavar{E}\ \isavar{ar}\ \isavar{lv}\ \isavar{ante}\ \isavar{X}\ {\isacharparenleft}{\kern0pt}{\isasymlambda}{\isacharunderscore}{\kern0pt}\ {\isacharunderscore}{\kern0pt}{\isachardot}{\kern0pt}\ {\isacharbrackleft}{\kern0pt}{\isacharbrackright}{\kern0pt}{\isacharparenright}{\kern0pt}\ \isabound{H}\ \isabound{c}}%
}%
\SNIP{Hybrids-Paper-Statements:thm:sri-tab-re-def-0}{%
\isakeywordONE{thm}\isamarkupfalse%
\ sri{\isacharunderscore}{\kern0pt}tab{\isacharunderscore}{\kern0pt}re{\isacharunderscore}{\kern0pt}def%
\isanewline%
}%
\SNIP{Hybrids-Paper-Statements:thm:sri-tab-re-def-1}{%
\isa{\isaconst{sri{\isacharunderscore}{\kern0pt}tab{\isacharunderscore}{\kern0pt}re}\ \isavar{slt}\ \isavar{sR}\ \isavar{E}\ \isavar{ar}\ \isavar{lv}\ \isavar{ante}\ \isavar{arC}\ \isavar{anteC}\ {\isasymequiv}\ \isaconst{sri{\isacharunderscore}{\kern0pt}tab}\ \isavar{slt}\ \isavar{sR}\ \isavar{E}\ \isavar{ar}\ \isavar{lv}\ \isavar{ante}\ {\isasymand}\ \isaconst{sri{\isacharunderscore}{\kern0pt}tab{\isacharunderscore}{\kern0pt}re{\isacharunderscore}{\kern0pt}axioms}\ \isavar{E}\ \isavar{ar}\ \isavar{ante}\ \isavar{arC}\ \isavar{anteC}}%
}%
\SNIP{Hybrids-Paper-Statements:thm:sri-tab-re-axioms-def+1-0}{%
\isakeywordONE{thm}\isamarkupfalse%
\ sri{\isacharunderscore}{\kern0pt}tab{\isacharunderscore}{\kern0pt}re{\isacharunderscore}{\kern0pt}axioms{\isacharunderscore}{\kern0pt}def%
\isanewline%
}%
\SNIP{Hybrids-Paper-Statements:thm:sri-tab-re-axioms-def+1-1}{%
\isa{\isaconst{sri{\isacharunderscore}{\kern0pt}tab{\isacharunderscore}{\kern0pt}re{\isacharunderscore}{\kern0pt}axioms}\ \isavar{E}\ \isavar{ar}\ \isavar{ante}\ \isavar{arC}\ \isavar{anteC}\ {\isasymequiv}\ {\isacharparenleft}{\kern0pt}\isaconst{n{\isadigit{2}}pr}\ {\isacharparenleft}{\kern0pt}{\isasymlambda}\isabound{x}\ \isabound{y}{\isachardot}{\kern0pt}\ {\isasymlbrace}\isabound{x}\ {\isasymin}\ \isavar{E}{\isasymrbrace}{\isacharparenright}{\kern0pt}\ {\isasymand}\ \isaconst{n{\isadigit{2}}pr}\ \isavar{arC}{\isacharparenright}{\kern0pt}\ {\isasymand}\ {\isacharparenleft}{\kern0pt}{\isasymforall}\isabound{k}\ \isabound{y}{\isachardot}{\kern0pt}\ \isabound{k}\ {\isasymin}\ \isavar{E}\ {\isasymlongrightarrow}\ \isavar{arC}\ \isabound{k}\ \isabound{y}\ {\isacharequal}{\kern0pt}\ \isavar{ar}\ \isabound{k}{\isacharparenright}{\kern0pt}\ {\isasymand}\ \isaconst{n{\isadigit{2}}pr}\ \isavar{anteC}\ {\isasymand}\ {\isacharparenleft}{\kern0pt}{\isasymforall}\isabound{k}\ \isabound{ts}{\isachardot}{\kern0pt}\ \isabound{k}\ {\isasymin}\ \isavar{E}\ {\isasymlongrightarrow}\ \isaconst{length}\ \isabound{ts}\ {\isacharequal}{\kern0pt}\ \isavar{ar}\ \isabound{k}\ {\isasymlongrightarrow}\ \isavar{anteC}\ \isabound{k}\ {\isasymlbrace}\isabound{ts}{\isasymrbrace}\ {\isacharequal}{\kern0pt}\ {\isasymlbrace}\isavar{ante}\ \isabound{k}\ \isabound{ts}{\isasymrbrace}{\isacharparenright}{\kern0pt}}%
}%
\SNIP{Hybrids-Paper-Statements:thm:sri-tab-rev-def-0}{%
\isakeywordONE{thm}\isamarkupfalse%
\ sri{\isacharunderscore}{\kern0pt}tab{\isacharunderscore}{\kern0pt}rev{\isacharunderscore}{\kern0pt}def%
\isanewline%
}%
\SNIP{Hybrids-Paper-Statements:thm:sri-tab-rev-def-1}{%
\isa{\isaconst{sri{\isacharunderscore}{\kern0pt}tab{\isacharunderscore}{\kern0pt}rev}\ \isavar{slt}\ \isavar{sR}\ \isavar{E}\ \isavar{ar}\ \isavar{lv}\ \isavar{ante}\ \isavar{arC}\ \isavar{anteC}\ {\isasymequiv}\ \isaconst{sri{\isacharunderscore}{\kern0pt}tab{\isacharunderscore}{\kern0pt}re}\ \isavar{slt}\ \isavar{sR}\ \isavar{E}\ \isavar{ar}\ \isavar{lv}\ \isavar{ante}\ \isavar{arC}\ \isavar{anteC}\ {\isasymand}\ \isaconst{sri{\isacharunderscore}{\kern0pt}ordv}\ \isavar{slt}\ \isavar{sR}}%
}%
\SNIP{Hybrids-Paper-Statements:thm:gcalc-ati-def-0}{%
\isakeywordONE{thm}\isamarkupfalse%
\ gcalc{\isacharunderscore}{\kern0pt}ati{\isacharunderscore}{\kern0pt}def%
\isanewline%
}%
\SNIP{Hybrids-Paper-Statements:thm:gcalc-ati-def-1}{%
\isa{\isaconst{gcalc{\isacharunderscore}{\kern0pt}ati}\ \isavar{ent}\ {\isasymequiv}\ \isaconst{gcalc}\ \isavar{ent}\ {\isasymand}\ \isaconst{gcalc{\isacharunderscore}{\kern0pt}ati{\isacharunderscore}{\kern0pt}axioms}\ \isavar{ent}}%
}%
\SNIP{Hybrids-Paper-Statements:thm:gcalc-ati-axioms-def-0}{%
\isakeywordONE{thm}\isamarkupfalse%
\ gcalc{\isacharunderscore}{\kern0pt}ati{\isacharunderscore}{\kern0pt}axioms{\isacharunderscore}{\kern0pt}def%
\isanewline%
}%
\SNIP{Hybrids-Paper-Statements:thm:gcalc-ati-axioms-def-1}{%
\isa{\isaconst{gcalc{\isacharunderscore}{\kern0pt}ati{\isacharunderscore}{\kern0pt}axioms}\ \isavar{ent}\ {\isasymequiv}\ {\isasymforall}\isabound{{\isasymGamma}}\ \isabound{u}{\isachardot}{\kern0pt}\ \isavar{ent}\ \isabound{{\isasymGamma}}\ {\isacharparenleft}{\kern0pt}\isaconst{rga{\isachardot}{\kern0pt}trmApp}\ \isactrlbold A\ {\isacharparenleft}{\kern0pt}\isactrlbold {\isasymlambda}\isaconst{rga{\isachardot}{\kern0pt}trmTypeBool}\ {\isacharparenleft}{\kern0pt}\isaconst{rga{\isachardot}{\kern0pt}trmApp}\ {\isacharparenleft}{\kern0pt}{\isasymupharpoonleft}\isabound{u}{\isacharparenright}{\kern0pt}\ \isactrlbold v\isactrlsub {\isadigit{0}}{\isacharparenright}{\kern0pt}{\isacharparenright}{\kern0pt}{\isacharparenright}{\kern0pt}\ {\isasymlongrightarrow}\ \isavar{ent}\ \isabound{{\isasymGamma}}\ {\isacharparenleft}{\kern0pt}\isaconst{rga{\isachardot}{\kern0pt}trmTypeBool}\ {\isacharparenleft}{\kern0pt}\isaconst{rga{\isachardot}{\kern0pt}trmApp}\ \isactrlbold A\ \isabound{u}{\isacharparenright}{\kern0pt}{\isacharparenright}{\kern0pt}}%
}%
\SNIP{Hybrids-Paper-Statements:thm:sri-hostv-def+1-0}{%
\isakeywordONE{thm}\isamarkupfalse%
\ sri{\isacharunderscore}{\kern0pt}hostv{\isacharunderscore}{\kern0pt}def%
\isanewline%
}%
\SNIP{Hybrids-Paper-Statements:thm:sri-hostv-def+1-1}{%
\isa{\isaconst{sri{\isacharunderscore}{\kern0pt}hostv}\ \isavar{slt}\ \isavar{sR}\ \isavar{E}\ \isavar{ar}\ \isavar{lv}\ \isavar{ante}\ \isavar{X}\ {\isasymequiv}\ \isaconst{sri{\isacharunderscore}{\kern0pt}host}\ \isavar{slt}\ \isavar{sR}\ \isavar{E}\ \isavar{ar}\ \isavar{lv}\ \isavar{ante}\ \isavar{X}\ {\isasymand}\ \isaconst{sri{\isacharunderscore}{\kern0pt}ordv}\ \isavar{slt}\ \isavar{sR}}%
}%
\SNIP{Hybrids-Paper-Statements:thm:sri-host-lv-def-0}{%
\isakeywordONE{thm}\isamarkupfalse%
\ sri{\isacharunderscore}{\kern0pt}host{\isacharunderscore}{\kern0pt}lv{\isacharunderscore}{\kern0pt}def%
\isanewline%
}%
\SNIP{Hybrids-Paper-Statements:thm:sri-host-lv-def-1}{%
\isa{\isaconst{sri{\isacharunderscore}{\kern0pt}host{\isacharunderscore}{\kern0pt}lv}\ \isavar{slt}\ \isavar{sR}\ \isavar{E}\ \isavar{ar}\ \isavar{lv}\ \isavar{ante}\ \isavar{X}\ {\isasymequiv}\ \isaconst{sri{\isacharunderscore}{\kern0pt}hostv}\ \isavar{slt}\ \isavar{sR}\ \isavar{E}\ \isavar{ar}\ \isavar{lv}\ \isavar{ante}\ \isavar{X}\ {\isasymand}\ \isaconst{sri{\isacharunderscore}{\kern0pt}tab{\isacharunderscore}{\kern0pt}lv}\ \isavar{slt}\ \isavar{sR}\ \isavar{E}\ \isavar{ar}\ \isavar{lv}\ \isavar{ante}}%
}%
\SNIP{Hybrids-Paper-Statements:thm:sri-ord-def+1-0}{%
\isakeywordONE{thm}\isamarkupfalse%
\ sri{\isacharunderscore}{\kern0pt}ord{\isacharunderscore}{\kern0pt}def%
\isanewline%
}%
\SNIP{Hybrids-Paper-Statements:thm:sri-ord-def+1-1}{%
\isa{\isaconst{sri{\isacharunderscore}{\kern0pt}ord}\ \isavar{sR}\ {\isasymequiv}\ {\isacharparenleft}{\kern0pt}{\isasymforall}\isabound{r}{\isachardot}{\kern0pt}\ \isaconst{Syntax{\isacharunderscore}{\kern0pt}Term{\isachardot}{\kern0pt}closed}\ {\isacharparenleft}{\kern0pt}\isavar{sR}\ \isabound{r}{\isacharparenright}{\kern0pt}{\isacharparenright}{\kern0pt}\ {\isasymand}\ {\isacharparenleft}{\kern0pt}{\isasymforall}\isabound{r}{\isachardot}{\kern0pt}\ \isaconst{rga{\isachardot}{\kern0pt}wft}\ {\isacharparenleft}{\kern0pt}\isavar{sR}\ \isabound{r}{\isacharparenright}{\kern0pt}{\isacharparenright}{\kern0pt}}%
}%
\SNIP{Hybrids-Paper-Statements:thm:gzf-evalA-def-0}{%
\isakeywordONE{thm}\isamarkupfalse%
\ gzf{\isacharunderscore}{\kern0pt}evalA{\isacharunderscore}{\kern0pt}def%
\isanewline%
}%
\SNIP{Hybrids-Paper-Statements:thm:gzf-evalA-def-1}{%
\isa{\isaconst{gzf{\isacharunderscore}{\kern0pt}evalA}\ \isavar{mem}\ \isavar{memp}\ \isavar{mpair}\ \isavar{muni}\ \isavar{mpow}\ \isavar{mrep}\ \isavar{msep}\ \isavar{momg}\ \isavar{mch}\ \isavar{gzh}\ \isavar{gzv}\ {\isasymequiv}\ \isaconst{gz{\isacharunderscore}{\kern0pt}det}\ \isavar{mem}\ \isavar{memp}\ \isavar{mpair}\ \isavar{muni}\ \isavar{mpow}\ \isavar{mrep}\ \isavar{msep}\ \isavar{momg}\ \isavar{mch}\ \isavar{gzh}\ \isavar{gzv}\ {\isasymand}\ \isaconst{gzf{\isacharunderscore}{\kern0pt}evalA{\isacharunderscore}{\kern0pt}axioms}\ \isavar{gzv}}%
}%
\SNIP{Hybrids-Paper-Statements:thm:gzf-evalA-axioms-def-0}{%
\isakeywordONE{thm}\isamarkupfalse%
\ gzf{\isacharunderscore}{\kern0pt}evalA{\isacharunderscore}{\kern0pt}axioms{\isacharunderscore}{\kern0pt}def%
\isanewline%
}%
\SNIP{Hybrids-Paper-Statements:thm:gzf-evalA-axioms-def-1}{%
\isa{\isaconst{gzf{\isacharunderscore}{\kern0pt}evalA{\isacharunderscore}{\kern0pt}axioms}\ \isavar{gzv}\ {\isasymequiv}\ {\isasymforall}\isabound{{\isasymsigma}}\ \isabound{{\isasymrho}{\isadigit{0}}}\ \isabound{{\isasymrho}}\ \isabound{t}\ \isabound{r}{\isachardot}{\kern0pt}\ \isaconst{gz{\isacharunderscore}{\kern0pt}fp{\isachardot}{\kern0pt}okV}\ \isavar{gzv}\ \isabound{{\isasymsigma}}\ \isabound{{\isasymrho}{\isadigit{0}}}\ \isabound{{\isasymrho}}\ {\isasymlongrightarrow}\ \isavar{gzv}\ \isabound{{\isasymrho}{\isadigit{0}}}\ {\isacharparenleft}{\kern0pt}\isabound{{\isasymsigma}}\ {\isasymdownharpoonleft}\ \isabound{t}{\isacharparenright}{\kern0pt}\ \isabound{r}\ {\isacharequal}{\kern0pt}\ \isavar{gzv}\ \isabound{{\isasymrho}}\ \isabound{t}\ \isabound{r}}%
}%
\SNIP{Hybrids-Paper-Statements:thm:gtg-modelN-def-0}{%
\isakeywordONE{thm}\isamarkupfalse%
\ gtg{\isacharunderscore}{\kern0pt}modelN{\isacharunderscore}{\kern0pt}def%
\isanewline%
}%
\SNIP{Hybrids-Paper-Statements:thm:gtg-modelN-def-1}{%
\isa{\isaconst{gtg{\isacharunderscore}{\kern0pt}modelN}\ \isavar{mem}\ \isavar{memp}\ \isavar{mpair}\ \isavar{muni}\ \isavar{mpow}\ \isavar{mrep}\ \isavar{msep}\ \isavar{momg}\ \isavar{mch}\ \isavar{gzh}\ \isavar{gzv}\ \isavar{n}\ {\isasymequiv}\ \isaconst{gz{\isacharunderscore}{\kern0pt}fpmodel}\ \isavar{mem}\ \isavar{memp}\ \isavar{mpair}\ \isavar{muni}\ \isavar{mpow}\ \isavar{mrep}\ \isavar{msep}\ \isavar{momg}\ \isavar{mch}\ \isavar{gzh}\ \isavar{gzv}\ {\isasymand}\ \isaconst{gtg{\isacharunderscore}{\kern0pt}modelN{\isacharunderscore}{\kern0pt}axioms}\ \isavar{mem}\ \isavar{n}}%
}%
\SNIP{Hybrids-Paper-Statements:thm:gtg-modelN-axioms-def-0}{%
\isakeywordONE{thm}\isamarkupfalse%
\ gtg{\isacharunderscore}{\kern0pt}modelN{\isacharunderscore}{\kern0pt}axioms{\isacharunderscore}{\kern0pt}def%
\isanewline%
}%
\SNIP{Hybrids-Paper-Statements:thm:gtg-modelN-axioms-def-1}{%
\isa{\isaconst{gtg{\isacharunderscore}{\kern0pt}modelN{\isacharunderscore}{\kern0pt}axioms}\ \isavar{mem}\ \isavar{n}\ {\isasymequiv}\ \isaconst{gtg{\isacharunderscore}{\kern0pt}chain}\ \isavar{mem}\ \isavar{n}}%
}%
\SNIP{Hybrids-Paper-Statements:thm:gtg-pibCh-def-0}{%
\isakeywordONE{thm}\isamarkupfalse%
\ gtg{\isacharunderscore}{\kern0pt}pibCh{\isacharunderscore}{\kern0pt}def%
\isanewline%
}%
\SNIP{Hybrids-Paper-Statements:thm:gtg-pibCh-def-1}{%
\isa{\isaconst{gtg{\isacharunderscore}{\kern0pt}pibCh}\ \isavar{sS}\ \isavar{sEq}\ \isavar{sMem}\ \isavar{sAll}\ \isavar{W}\ \isavar{HS}\ \isavar{ent}\ \isavar{sEmp}\ \isavar{sPair}\ \isavar{sUni}\ \isavar{sPow}\ \isavar{sSep}\ \isavar{sRep}\ \isavar{sCh}\ {\isasymequiv}\ \isaconst{gml{\isacharunderscore}{\kern0pt}pib}\ \isavar{sS}\ \isavar{sEq}\ \isavar{sMem}\ \isavar{sAll}\ \isavar{W}\ \isavar{HS}\ \isavar{ent}\ \isavar{sEmp}\ \isavar{sPair}\ \isavar{sUni}\ \isavar{sPow}\ \isavar{sSep}\ \isavar{sRep}\ {\isasymand}\ \isaconst{gsetW{\isacharunderscore}{\kern0pt}choice}\ \isavar{sS}\ \isavar{sEq}\ \isavar{sMem}\ \isavar{sAll}\ \isavar{W}\ \isavar{HS}\ \isavar{ent}\ \isavar{sCh}}%
}%
\SNIP{Hybrids-Paper-Statements:thm:gtg-pibC-def-0}{%
\isakeywordONE{thm}\isamarkupfalse%
\ gtg{\isacharunderscore}{\kern0pt}pibC{\isacharunderscore}{\kern0pt}def%
\isanewline%
}%
\SNIP{Hybrids-Paper-Statements:thm:gtg-pibC-def-1}{%
\isa{\isaconst{gtg{\isacharunderscore}{\kern0pt}pibC}\ \isavar{sS}\ \isavar{sEq}\ \isavar{sMem}\ \isavar{sAll}\ \isavar{W}\ \isavar{HS}\ \isavar{ent}\ \isavar{sEmp}\ \isavar{sPair}\ \isavar{sUni}\ \isavar{sPow}\ \isavar{sSep}\ \isavar{sRep}\ \isavar{sCh}\ {\isasymequiv}\ \isaconst{gtg{\isacharunderscore}{\kern0pt}pibF}\ \isavar{sS}\ \isavar{sEq}\ \isavar{sMem}\ \isavar{sAll}\ \isavar{W}\ \isavar{HS}\ \isavar{ent}\ \isavar{sEmp}\ \isavar{sPair}\ \isavar{sUni}\ \isavar{sPow}\ \isavar{sSep}\ \isavar{sRep}\ {\isasymand}\ \isaconst{gsetW{\isacharunderscore}{\kern0pt}choice}\ \isavar{sS}\ \isavar{sEq}\ \isavar{sMem}\ \isavar{sAll}\ \isavar{W}\ \isavar{HS}\ \isavar{ent}\ \isavar{sCh}}%
}%
\SNIP{Hybrids-Paper-Statements:thm:gz-fpmodel-core-def-0}{%
\isakeywordONE{thm}\isamarkupfalse%
\ gz{\isacharunderscore}{\kern0pt}fpmodel{\isacharunderscore}{\kern0pt}core{\isacharunderscore}{\kern0pt}def%
\isanewline%
}%
\SNIP{Hybrids-Paper-Statements:thm:gz-fpmodel-core-def-1}{%
\isa{\isaconst{gz{\isacharunderscore}{\kern0pt}fpmodel{\isacharunderscore}{\kern0pt}core}\ \isavar{mem}\ \isavar{memp}\ \isavar{mpair}\ \isavar{muni}\ \isavar{mpow}\ \isavar{mrep}\ \isavar{msep}\ \isavar{momg}\ \isavar{mch}\ \isavar{gzh}\ \isavar{gzv}\ {\isasymequiv}\ {\isacharparenleft}{\kern0pt}{\isacharparenleft}{\kern0pt}\isaconst{gzw{\isacharunderscore}{\kern0pt}sepA}\ \isavar{mem}\ \isavar{memp}\ \isavar{mpair}\ \isavar{muni}\ \isavar{mpow}\ \isavar{mrep}\ \isavar{msep}\ \isavar{momg}\ \isavar{mch}\ \isavar{gzh}\ \isavar{gzv}\ {\isasymand}\ \isaconst{gzw{\isacharunderscore}{\kern0pt}repA}\ \isavar{mem}\ \isavar{memp}\ \isavar{mpair}\ \isavar{muni}\ \isavar{mpow}\ \isavar{mrep}\ \isavar{msep}\ \isavar{momg}\ \isavar{mch}\ \isavar{gzh}\ \isavar{gzv}{\isacharparenright}{\kern0pt}\ {\isasymand}\ \isaconst{gzw{\isacharunderscore}{\kern0pt}chA}\ \isavar{mem}\ \isavar{memp}\ \isavar{mpair}\ \isavar{muni}\ \isavar{mpow}\ \isavar{mrep}\ \isavar{msep}\ \isavar{momg}\ \isavar{mch}\ \isavar{gzh}\ \isavar{gzv}\ {\isasymand}\ \isaconst{gzw{\isacharunderscore}{\kern0pt}found{\isacharunderscore}{\kern0pt}decA}\ \isavar{mem}\ \isavar{memp}\ \isavar{mpair}\ \isavar{muni}\ \isavar{mpow}\ \isavar{mrep}\ \isavar{msep}\ \isavar{momg}\ \isavar{mch}\ \isavar{gzh}\ \isavar{gzv}\ {\isasymand}\ \isaconst{gzw{\isacharunderscore}{\kern0pt}foundA}\ \isavar{mem}\ \isavar{memp}\ \isavar{mpair}\ \isavar{muni}\ \isavar{mpow}\ \isavar{mrep}\ \isavar{msep}\ \isavar{momg}\ \isavar{mch}\ \isavar{gzh}\ \isavar{gzv}{\isacharparenright}{\kern0pt}\ {\isasymand}\ {\isacharparenleft}{\kern0pt}\isaconst{zm{\isacharunderscore}{\kern0pt}ext}\ \isavar{mem}\ {\isasymand}\ \isaconst{zm{\isacharunderscore}{\kern0pt}empty}\ \isavar{mem}\ \isavar{memp}{\isacharparenright}{\kern0pt}\ {\isasymand}\ \isaconst{zm{\isacharunderscore}{\kern0pt}pair}\ \isavar{mem}\ \isavar{mpair}\ {\isasymand}\ \isaconst{zm{\isacharunderscore}{\kern0pt}union}\ \isavar{mem}\ \isavar{muni}\ {\isasymand}\ \isaconst{zm{\isacharunderscore}{\kern0pt}pow}\ \isavar{mem}\ \isavar{mpow}}%
}%
\SNIP{Hybrids-Paper-Statements:thm:cz-zfa-def-0}{%
\isakeywordONE{thm}\isamarkupfalse%
\ cz{\isacharunderscore}{\kern0pt}zfa{\isacharunderscore}{\kern0pt}def%
\isanewline%
}%
\SNIP{Hybrids-Paper-Statements:thm:cz-zfa-def-1}{%
\isa{\isaconst{cz{\isacharunderscore}{\kern0pt}zfa}\ \isavar{sS}\ \isavar{sEq}\ \isavar{sMem}\ \isavar{sAll}\ \isavar{W}\ \isavar{HS}\ \isavar{ent}\ \isavar{sPair}\ \isavar{sUni}\ \isavar{sSep}\ \isavar{sEmp}\ \isavar{sRep}\ \isavar{sPow}\ \isavar{sCh}\ {\isasymequiv}\ \isaconst{kur{\isacharunderscore}{\kern0pt}fo{\isacharunderscore}{\kern0pt}nind}\ \isavar{sS}\ \isavar{sEq}\ \isavar{sMem}\ \isavar{sAll}\ \isavar{W}\ \isavar{HS}\ \isavar{ent}\ \isavar{sPair}\ \isavar{sUni}\ \isavar{sSep}\ \isavar{sEmp}\ \isavar{sRep}\ {\isasymand}\ \isaconst{gzfW{\isacharunderscore}{\kern0pt}fin}\ \isavar{sS}\ \isavar{sEq}\ \isavar{sMem}\ \isavar{sAll}\ \isavar{W}\ \isavar{HS}\ \isavar{ent}\ \isavar{sEmp}\ \isavar{sPair}\ \isavar{sUni}\ \isavar{sPow}\ \isavar{sSep}\ \isavar{sRep}\ \isavar{sCh}}%
}%
\SNIP{Hybrids-Paper-Statements:thm:fo-struct-def-0}{%
\isakeywordONE{thm}\isamarkupfalse%
\ fo{\isacharunderscore}{\kern0pt}struct{\isacharunderscore}{\kern0pt}def%
\isanewline%
}%
\SNIP{Hybrids-Paper-Statements:thm:fo-struct-def-1}{%
\isa{\isaconst{fo{\isacharunderscore}{\kern0pt}struct}\ \isavar{W}\ \isavar{HS}\ \isavar{ent}\ \isavar{Dm}\ \isavar{Eq}\ \isavar{Qf}\ \isavar{Ep}\ \isavar{ehC}\ \isavar{etC}\ \isavar{E{\isadigit{0}}{\isachardot}{\kern0pt}{\isadigit{0}}}\ \isavar{Cn}\ \isavar{At}\ {\isasymequiv}\ \isaconst{fo{\isacharunderscore}{\kern0pt}env}\ \isavar{W}\ \isavar{HS}\ \isavar{ent}\ \isavar{Dm}\ \isavar{Eq}\ \isavar{Qf}\ \isavar{Ep}\ \isavar{ehC}\ \isavar{etC}\ \isavar{E{\isadigit{0}}{\isachardot}{\kern0pt}{\isadigit{0}}}\ \isavar{Cn}\ {\isasymand}\ \isaconst{fo{\isacharunderscore}{\kern0pt}struct{\isacharunderscore}{\kern0pt}axioms}\ \isavar{W}\ \isavar{At}}%
}%
\SNIP{Hybrids-Paper-Statements:thm:fo-struct-axioms-def-0}{%
\isakeywordONE{thm}\isamarkupfalse%
\ fo{\isacharunderscore}{\kern0pt}struct{\isacharunderscore}{\kern0pt}axioms{\isacharunderscore}{\kern0pt}def%
\isanewline%
}%
\SNIP{Hybrids-Paper-Statements:thm:fo-struct-axioms-def-1}{%
\isa{\isaconst{fo{\isacharunderscore}{\kern0pt}struct{\isacharunderscore}{\kern0pt}axioms}\ \isavar{W}\ \isavar{At}\ {\isasymequiv}\ {\isacharparenleft}{\kern0pt}{\isasymforall}\isabound{g}\ \isabound{c}\ \isabound{e}{\isachardot}{\kern0pt}\ \isabound{g}\ {\isasymdownharpoonleft}\ \isavar{At}\ \isabound{c}\ \isabound{e}\ {\isacharequal}{\kern0pt}\ \isavar{At}\ {\isacharparenleft}{\kern0pt}\isabound{g}\ {\isasymdownharpoonleft}\ \isabound{c}{\isacharparenright}{\kern0pt}\ {\isacharparenleft}{\kern0pt}\isabound{g}\ {\isasymdownharpoonleft}\ \isabound{e}{\isacharparenright}{\kern0pt}{\isacharparenright}{\kern0pt}\ {\isasymand}\ {\isacharparenleft}{\kern0pt}{\isasymforall}\isabound{c}\ \isabound{e}{\isachardot}{\kern0pt}\ \isavar{W}\ {\isacharparenleft}{\kern0pt}\isavar{At}\ \isabound{c}\ \isabound{e}{\isacharparenright}{\kern0pt}\ {\isacharequal}{\kern0pt}\ {\isacharparenleft}{\kern0pt}\isavar{W}\ \isabound{c}\ {\isasymand}\ \isavar{W}\ \isabound{e}{\isacharparenright}{\kern0pt}{\isacharparenright}{\kern0pt}}%
}%
\SNIP{Hybrids-Paper-Statements:thm:kur-fo-def-0}{%
\isakeywordONE{thm}\isamarkupfalse%
\ kur{\isacharunderscore}{\kern0pt}fo{\isacharunderscore}{\kern0pt}def%
\isanewline%
}%
\SNIP{Hybrids-Paper-Statements:thm:kur-fo-def-1}{%
\isa{\isaconst{kur{\isacharunderscore}{\kern0pt}fo}\ \isavar{sS}\ \isavar{sEq}\ \isavar{sMem}\ \isavar{sAll}\ \isavar{W}\ \isavar{HS}\ \isavar{ent}\ \isavar{sPair}\ \isavar{sUni}\ \isavar{sSep}\ \isavar{sEmp}\ \isavar{sRep}\ {\isasymequiv}\ \isaconst{kur{\isacharunderscore}{\kern0pt}cnd}\ \isavar{sS}\ \isavar{sEq}\ \isavar{sMem}\ \isavar{sAll}\ \isavar{W}\ \isavar{HS}\ \isavar{ent}\ \isavar{sPair}\ \isavar{sUni}\ \isavar{sSep}\ \isavar{sEmp}\ \isavar{sRep}\ {\isasymand}\ \isaconst{gcalc{\isacharunderscore}{\kern0pt}sig{\isacharunderscore}{\kern0pt}spineR}\ \isavar{W}\ \isavar{HS}\ \isavar{ent}}%
}%
\SNIP{Hybrids-Paper-Statements:context:rga-syntax+2-0}{%
\isakeywordONE{context}\isamarkupfalse%
\ rga{\isacharunderscore}{\kern0pt}syntax%
}%
\SNIP{Hybrids-Paper-Statements:thm:gzf-ent-mono+1-0}{%
\isakeywordONE{thm}\isamarkupfalse%
\ gzf{\isacharunderscore}{\kern0pt}ent{\isacharunderscore}{\kern0pt}mono%
\isanewline%
}%
\SNIP{Hybrids-Paper-Statements:thm:gzf-ent-mono+1-1}{%
\isa{{\isasymlbrakk}\isaconst{gzf{\isacharunderscore}{\kern0pt}le}\ \isavar{gp}\ \isavar{gq}{\isacharsemicolon}{\kern0pt}\ \isaconst{gzf{\isacharunderscore}{\kern0pt}ent}\ \isavar{gp}\ \isavar{{\isasymGamma}}\ \isavar{c}{\isasymrbrakk}\ {\isasymLongrightarrow}\ \isaconst{gzf{\isacharunderscore}{\kern0pt}ent}\ \isavar{gq}\ \isavar{{\isasymGamma}}\ \isavar{c}}%
}%
\SNIP{Hybrids-Paper-Statements:thm:gzf-rga-embed+1-0}{%
\isakeywordONE{thm}\isamarkupfalse%
\ gzf{\isacharunderscore}{\kern0pt}rga{\isacharunderscore}{\kern0pt}embed%
\isanewline%
}%
\SNIP{Hybrids-Paper-Statements:thm:gzf-rga-embed+1-1}{%
\isa{\isaconst{prf{\isacharunderscore}{\kern0pt}derives{\isachardot}{\kern0pt}entails}\ \isaconst{rga{\isachardot}{\kern0pt}derives}\ \isavar{H}\ \isavar{c}\ {\isasymLongrightarrow}\ \isaconst{gzf{\isacharunderscore}{\kern0pt}ent}\ \isavar{gp}\ \isavar{H}\ \isavar{c}}%
}%
\SNIP{Hybrids-Paper-Statements:thm:gzf-pure-fm-decided+1-0}{%
\isakeywordONE{thm}\isamarkupfalse%
\ gzf{\isacharunderscore}{\kern0pt}pure{\isacharunderscore}{\kern0pt}fm{\isacharunderscore}{\kern0pt}decided%
\isanewline%
}%
\SNIP{Hybrids-Paper-Statements:thm:gzf-pure-fm-decided+1-1}{%
\isa{{\isasymlbrakk}\isaconst{PSati}\ {\isasymin}\ \isavar{gp}{\isacharsemicolon}{\kern0pt}\ \isaconst{gset{\isacharunderscore}{\kern0pt}ops{\isachardot}{\kern0pt}pure{\isacharunderscore}{\kern0pt}fm}\ \isaconst{gzEq}\ \isaconst{gzMem}\ \isaconst{gzAll}\ \isavar{k}\ \isavar{{\isasymphi}}{\isacharsemicolon}{\kern0pt}\ {\isasymAnd}\isabound{i}{\isachardot}{\kern0pt}\ \isabound{i}\ {\isacharless}{\kern0pt}\ \isavar{k}\ {\isasymLongrightarrow}\ \isaconst{gzS}\ {\isacharparenleft}{\kern0pt}\isaconst{trmVar}\ \isabound{i}{\isacharparenright}{\kern0pt}\ {\isacharbar}{\kern0pt}{\isasymin}{\isacharbar}{\kern0pt}\ \isavar{{\isasymGamma}}{\isasymrbrakk}\ {\isasymLongrightarrow}\ \isaconst{gzf{\isacharunderscore}{\kern0pt}ent}\ \isavar{gp}\ \isavar{{\isasymGamma}}\ {\isacharparenleft}{\kern0pt}\isavar{{\isasymphi}}\ \isactrlbold B{\isacharparenright}{\kern0pt}}%
}%
\SNIP{Hybrids-Paper-Statements:thm:gzf-zf-embed+1-0}{%
\isakeywordONE{thm}\isamarkupfalse%
\ gzf{\isacharunderscore}{\kern0pt}zf{\isacharunderscore}{\kern0pt}embed%
\isanewline%
}%
\SNIP{Hybrids-Paper-Statements:thm:gzf-zf-embed+1-1}{%
\isa{{\isasymlbrakk}\isaconst{PSati}\ {\isasymin}\ \isavar{gp}{\isacharsemicolon}{\kern0pt}\ \isaconst{PInf}\ {\isasymin}\ \isavar{gp}{\isacharsemicolon}{\kern0pt}\ \isaconst{prf{\isacharunderscore}{\kern0pt}derives{\isachardot}{\kern0pt}valid}\ {\isacharparenleft}{\kern0pt}\isaconst{zf{\isacharunderscore}{\kern0pt}syntax{\isachardot}{\kern0pt}derives}\ {\isasymlbrace}\isaconst{roNot}{\isasymrbrace}\ {\isasymlbrace}\isaconst{roOr}{\isasymrbrace}\ {\isasymlbrace}\isaconst{roEq}{\isasymrbrace}\ {\isadigit{1}}{\isadigit{0}}\ {\isadigit{1}}{\isadigit{1}}\ \isavar{wac}{\isacharparenright}{\kern0pt}\ \isavar{P}{\isacharsemicolon}{\kern0pt}\ \isaconst{zf{\isacharunderscore}{\kern0pt}syntax{\isachardot}{\kern0pt}zz{\isacharunderscore}{\kern0pt}zwf{\isacharunderscore}{\kern0pt}prf}\ {\isasymlbrace}\isaconst{roNot}{\isasymrbrace}\ {\isasymlbrace}\isaconst{roOr}{\isasymrbrace}\ {\isasymlbrace}\isaconst{roEq}{\isasymrbrace}\ {\isadigit{1}}{\isadigit{0}}\ {\isadigit{1}}{\isadigit{1}}\ \isavar{P}{\isacharsemicolon}{\kern0pt}\ \isavar{P}\ {\isasymC}{\isasymlbrakk}\isavar{{\isasymGamma}}\ {\isasymturnstile}\ \isavar{c}{\isasymrbrakk}{\isacharsemicolon}{\kern0pt}\ {\isasymAnd}\isabound{i}{\isachardot}{\kern0pt}\ \isaconst{free}\ \isabound{i}\ \isavar{{\isasymGamma}}\ {\isasymLongrightarrow}\ \isabound{i}\ {\isacharbar}{\kern0pt}{\isasymin}{\isacharbar}{\kern0pt}\ \isavar{X}{\isacharsemicolon}{\kern0pt}\ {\isasymAnd}\isabound{i}{\isachardot}{\kern0pt}\ \isaconst{free}\ \isabound{i}\ \isavar{c}\ {\isasymLongrightarrow}\ \isabound{i}\ {\isacharbar}{\kern0pt}{\isasymin}{\isacharbar}{\kern0pt}\ \isavar{X}{\isasymrbrakk}\ {\isasymLongrightarrow}\ \isaconst{gzf{\isacharunderscore}{\kern0pt}ent}\ \isavar{gp}\ {\isacharparenleft}{\kern0pt}\isaconst{gset{\isacharunderscore}{\kern0pt}sigW{\isachardot}{\kern0pt}gzTh}\ \isaconst{gzS}\ \isavar{X}\ {\isacharbar}{\kern0pt}{\isasymunion}{\isacharbar}{\kern0pt}\ \isaconst{gset{\isacharunderscore}{\kern0pt}ops{\isachardot}{\kern0pt}gz{\isacharunderscore}{\kern0pt}tr}\ \isaconst{gzEq}\ \isaconst{gzMem}\ \isaconst{gzAll}\ {\isacharbar}{\kern0pt}{\isacharbackquote}{\kern0pt}{\isacharbar}{\kern0pt}\ \isavar{{\isasymGamma}}{\isacharparenright}{\kern0pt}\ {\isacharparenleft}{\kern0pt}\isaconst{gset{\isacharunderscore}{\kern0pt}ops{\isachardot}{\kern0pt}gz{\isacharunderscore}{\kern0pt}tr}\ \isaconst{gzEq}\ \isaconst{gzMem}\ \isaconst{gzAll}\ \isavar{c}{\isacharparenright}{\kern0pt}}%
}%
\SNIP{Hybrids-Paper-Statements:thm:gzf-zf-embed-closed+1-0}{%
\isakeywordONE{thm}\isamarkupfalse%
\ gzf{\isacharunderscore}{\kern0pt}zf{\isacharunderscore}{\kern0pt}embed{\isacharunderscore}{\kern0pt}closed%
\isanewline%
}%
\SNIP{Hybrids-Paper-Statements:thm:gzf-zf-embed-closed+1-1}{%
\isa{{\isasymlbrakk}\isaconst{PSati}\ {\isasymin}\ \isavar{gp}{\isacharsemicolon}{\kern0pt}\ \isaconst{PInf}\ {\isasymin}\ \isavar{gp}{\isacharsemicolon}{\kern0pt}\ \isaconst{prf{\isacharunderscore}{\kern0pt}derives{\isachardot}{\kern0pt}valid}\ {\isacharparenleft}{\kern0pt}\isaconst{zf{\isacharunderscore}{\kern0pt}syntax{\isachardot}{\kern0pt}derives}\ {\isasymlbrace}\isaconst{roNot}{\isasymrbrace}\ {\isasymlbrace}\isaconst{roOr}{\isasymrbrace}\ {\isasymlbrace}\isaconst{roEq}{\isasymrbrace}\ {\isadigit{1}}{\isadigit{0}}\ {\isadigit{1}}{\isadigit{1}}\ \isavar{wac}{\isacharparenright}{\kern0pt}\ \isavar{P}{\isacharsemicolon}{\kern0pt}\ \isaconst{zf{\isacharunderscore}{\kern0pt}syntax{\isachardot}{\kern0pt}zz{\isacharunderscore}{\kern0pt}zwf{\isacharunderscore}{\kern0pt}prf}\ {\isasymlbrace}\isaconst{roNot}{\isasymrbrace}\ {\isasymlbrace}\isaconst{roOr}{\isasymrbrace}\ {\isasymlbrace}\isaconst{roEq}{\isasymrbrace}\ {\isadigit{1}}{\isadigit{0}}\ {\isadigit{1}}{\isadigit{1}}\ \isavar{P}{\isacharsemicolon}{\kern0pt}\ \isavar{P}\ {\isasymC}{\isasymlbrakk}{\isacharbraceleft}{\kern0pt}{\isacharbar}{\kern0pt}{\isacharbar}{\kern0pt}{\isacharbraceright}{\kern0pt}\ {\isasymturnstile}\ \isavar{c}{\isasymrbrakk}{\isacharsemicolon}{\kern0pt}\ {\isasymAnd}\isabound{i}{\isachardot}{\kern0pt}\ {\isasymnot}\ \isaconst{free}\ \isabound{i}\ \isavar{c}{\isasymrbrakk}\ {\isasymLongrightarrow}\ \isaconst{gzf{\isacharunderscore}{\kern0pt}ent}\ \isavar{gp}\ {\isacharbraceleft}{\kern0pt}{\isacharbar}{\kern0pt}{\isacharbar}{\kern0pt}{\isacharbraceright}{\kern0pt}\ {\isacharparenleft}{\kern0pt}\isaconst{gset{\isacharunderscore}{\kern0pt}ops{\isachardot}{\kern0pt}gz{\isacharunderscore}{\kern0pt}tr}\ \isaconst{gzEq}\ \isaconst{gzMem}\ \isaconst{gzAll}\ \isavar{c}{\isacharparenright}{\kern0pt}}%
}%
\SNIP{Hybrids-Paper-Statements:thm:gzf-zf-consistency-transfer+1-0}{%
\isakeywordONE{thm}\isamarkupfalse%
\ gzf{\isacharunderscore}{\kern0pt}zf{\isacharunderscore}{\kern0pt}consistency{\isacharunderscore}{\kern0pt}transfer%
\isanewline%
}%
\SNIP{Hybrids-Paper-Statements:thm:gzf-zf-consistency-transfer+1-1}{%
\isa{{\isasymlbrakk}\isaconst{PSati}\ {\isasymin}\ \isavar{gp}{\isacharsemicolon}{\kern0pt}\ \isaconst{PInf}\ {\isasymin}\ \isavar{gp}{\isacharsemicolon}{\kern0pt}\ \isaconst{prf{\isacharunderscore}{\kern0pt}derives{\isachardot}{\kern0pt}valid}\ {\isacharparenleft}{\kern0pt}\isaconst{zf{\isacharunderscore}{\kern0pt}syntax{\isachardot}{\kern0pt}derives}\ {\isasymlbrace}\isaconst{roNot}{\isasymrbrace}\ {\isasymlbrace}\isaconst{roOr}{\isasymrbrace}\ {\isasymlbrace}\isaconst{roEq}{\isasymrbrace}\ {\isadigit{1}}{\isadigit{0}}\ {\isadigit{1}}{\isadigit{1}}\ \isavar{wac}{\isacharparenright}{\kern0pt}\ \isavar{P}{\isacharsemicolon}{\kern0pt}\ \isaconst{zf{\isacharunderscore}{\kern0pt}syntax{\isachardot}{\kern0pt}zz{\isacharunderscore}{\kern0pt}zwf{\isacharunderscore}{\kern0pt}prf}\ {\isasymlbrace}\isaconst{roNot}{\isasymrbrace}\ {\isasymlbrace}\isaconst{roOr}{\isasymrbrace}\ {\isasymlbrace}\isaconst{roEq}{\isasymrbrace}\ {\isadigit{1}}{\isadigit{0}}\ {\isadigit{1}}{\isadigit{1}}\ \isavar{P}{\isacharsemicolon}{\kern0pt}\ \isavar{P}\ {\isasymC}{\isasymlbrakk}{\isacharbraceleft}{\kern0pt}{\isacharbar}{\kern0pt}{\isacharbar}{\kern0pt}{\isacharbraceright}{\kern0pt}\ {\isasymturnstile}\ \isactrlbold {\isasymnot}\isactrlbold v\isactrlsub {\isadigit{0}}\ \isactrlbold {\isacharequal}{\kern0pt}\ \isactrlbold v\isactrlsub {\isadigit{0}}{\isasymrbrakk}{\isasymrbrakk}\ {\isasymLongrightarrow}\ \isaconst{gzf{\isacharunderscore}{\kern0pt}ent}\ \isavar{gp}\ {\isacharbraceleft}{\kern0pt}{\isacharbar}{\kern0pt}{\isacharbar}{\kern0pt}{\isacharbraceright}{\kern0pt}\ {\isacharparenleft}{\kern0pt}\isactrlbold {\isadigit{0}}\ \isactrlbold {\isacharequal}{\kern0pt}\ \isactrlbold {\isadigit{1}}{\isacharparenright}{\kern0pt}}%
}%
\SNIP{Hybrids-Paper-Statements:thm:gzf-base-zf-consistency-transfer+1-0}{%
\isakeywordONE{thm}\isamarkupfalse%
\ gzf{\isacharunderscore}{\kern0pt}base{\isacharunderscore}{\kern0pt}zf{\isacharunderscore}{\kern0pt}consistency{\isacharunderscore}{\kern0pt}transfer%
\isanewline%
}%
\SNIP{Hybrids-Paper-Statements:thm:gzf-base-zf-consistency-transfer+1-1}{%
\isa{{\isasymnot}\ \isaconst{gzf{\isacharunderscore}{\kern0pt}base{\isacharunderscore}{\kern0pt}ent}\ {\isacharbraceleft}{\kern0pt}{\isacharbar}{\kern0pt}{\isacharbar}{\kern0pt}{\isacharbraceright}{\kern0pt}\ {\isacharparenleft}{\kern0pt}\isactrlbold {\isadigit{0}}\ \isactrlbold {\isacharequal}{\kern0pt}\ \isactrlbold {\isadigit{1}}{\isacharparenright}{\kern0pt}\ {\isasymLongrightarrow}\ {\isasymnexists}\isabound{P}{\isachardot}{\kern0pt}\ \isaconst{prf{\isacharunderscore}{\kern0pt}derives{\isachardot}{\kern0pt}valid}\ {\isacharparenleft}{\kern0pt}\isaconst{zf{\isacharunderscore}{\kern0pt}syntax{\isachardot}{\kern0pt}derives}\ {\isasymlbrace}\isaconst{roNot}{\isasymrbrace}\ {\isasymlbrace}\isaconst{roOr}{\isasymrbrace}\ {\isasymlbrace}\isaconst{roEq}{\isasymrbrace}\ {\isadigit{1}}{\isadigit{0}}\ {\isadigit{1}}{\isadigit{1}}\ \isavar{wac}{\isacharparenright}{\kern0pt}\ \isabound{P}\ {\isasymand}\ \isaconst{zf{\isacharunderscore}{\kern0pt}syntax{\isachardot}{\kern0pt}zz{\isacharunderscore}{\kern0pt}zwf{\isacharunderscore}{\kern0pt}prf}\ {\isasymlbrace}\isaconst{roNot}{\isasymrbrace}\ {\isasymlbrace}\isaconst{roOr}{\isasymrbrace}\ {\isasymlbrace}\isaconst{roEq}{\isasymrbrace}\ {\isadigit{1}}{\isadigit{0}}\ {\isadigit{1}}{\isadigit{1}}\ \isabound{P}\ {\isasymand}\ \isabound{P}\ {\isasymC}{\isasymlbrakk}{\isacharbraceleft}{\kern0pt}{\isacharbar}{\kern0pt}{\isacharbar}{\kern0pt}{\isacharbraceright}{\kern0pt}\ {\isasymturnstile}\ \isactrlbold {\isasymnot}\isactrlbold v\isactrlsub {\isadigit{0}}\ \isactrlbold {\isacharequal}{\kern0pt}\ \isactrlbold v\isactrlsub {\isadigit{0}}{\isasymrbrakk}}%
}%
\SNIP{Hybrids-Paper-Statements:thm:gzf-full-zf-consistency-transfer+1-0}{%
\isakeywordONE{thm}\isamarkupfalse%
\ gzf{\isacharunderscore}{\kern0pt}full{\isacharunderscore}{\kern0pt}zf{\isacharunderscore}{\kern0pt}consistency{\isacharunderscore}{\kern0pt}transfer%
\isanewline%
}%
\SNIP{Hybrids-Paper-Statements:thm:gzf-full-zf-consistency-transfer+1-1}{%
\isa{{\isasymnot}\ \isaconst{gzf{\isacharunderscore}{\kern0pt}full{\isacharunderscore}{\kern0pt}ent}\ {\isacharbraceleft}{\kern0pt}{\isacharbar}{\kern0pt}{\isacharbar}{\kern0pt}{\isacharbraceright}{\kern0pt}\ {\isacharparenleft}{\kern0pt}\isactrlbold {\isadigit{0}}\ \isactrlbold {\isacharequal}{\kern0pt}\ \isactrlbold {\isadigit{1}}{\isacharparenright}{\kern0pt}\ {\isasymLongrightarrow}\ {\isasymnexists}\isabound{P}{\isachardot}{\kern0pt}\ \isaconst{prf{\isacharunderscore}{\kern0pt}derives{\isachardot}{\kern0pt}valid}\ {\isacharparenleft}{\kern0pt}\isaconst{zf{\isacharunderscore}{\kern0pt}syntax{\isachardot}{\kern0pt}derives}\ {\isasymlbrace}\isaconst{roNot}{\isasymrbrace}\ {\isasymlbrace}\isaconst{roOr}{\isasymrbrace}\ {\isasymlbrace}\isaconst{roEq}{\isasymrbrace}\ {\isadigit{1}}{\isadigit{0}}\ {\isadigit{1}}{\isadigit{1}}\ \isavar{wac}{\isacharparenright}{\kern0pt}\ \isabound{P}\ {\isasymand}\ \isaconst{zf{\isacharunderscore}{\kern0pt}syntax{\isachardot}{\kern0pt}zz{\isacharunderscore}{\kern0pt}zwf{\isacharunderscore}{\kern0pt}prf}\ {\isasymlbrace}\isaconst{roNot}{\isasymrbrace}\ {\isasymlbrace}\isaconst{roOr}{\isasymrbrace}\ {\isasymlbrace}\isaconst{roEq}{\isasymrbrace}\ {\isadigit{1}}{\isadigit{0}}\ {\isadigit{1}}{\isadigit{1}}\ \isabound{P}\ {\isasymand}\ \isabound{P}\ {\isasymC}{\isasymlbrakk}{\isacharbraceleft}{\kern0pt}{\isacharbar}{\kern0pt}{\isacharbar}{\kern0pt}{\isacharbraceright}{\kern0pt}\ {\isasymturnstile}\ \isactrlbold {\isasymnot}\isactrlbold v\isactrlsub {\isadigit{0}}\ \isactrlbold {\isacharequal}{\kern0pt}\ \isactrlbold v\isactrlsub {\isadigit{0}}{\isasymrbrakk}}%
}%
\SNIP{Hybrids-Paper-Statements:thm:gzf-zf-consistency-transfer-fin+1-0}{%
\isakeywordONE{thm}\isamarkupfalse%
\ gzf{\isacharunderscore}{\kern0pt}zf{\isacharunderscore}{\kern0pt}consistency{\isacharunderscore}{\kern0pt}transfer{\isacharunderscore}{\kern0pt}fin%
\isanewline%
}%
\SNIP{Hybrids-Paper-Statements:thm:gzf-zf-consistency-transfer-fin+1-1}{%
\isa{{\isasymlbrakk}\isaconst{PSati}\ {\isasymin}\ \isavar{gp}{\isacharsemicolon}{\kern0pt}\ \isaconst{prf{\isacharunderscore}{\kern0pt}derives{\isachardot}{\kern0pt}valid}\ {\isacharparenleft}{\kern0pt}\isaconst{gz{\isacharunderscore}{\kern0pt}zder}\ {\isacharparenleft}{\kern0pt}{\isasymlambda}{\isacharunderscore}{\kern0pt}{\isachardot}{\kern0pt}\ \isaconst{True}{\isacharparenright}{\kern0pt}\ {\isacharparenleft}{\kern0pt}{\isasymlambda}\isabound{c}{\isachardot}{\kern0pt}\ \isabound{c}\ {\isasymnoteq}\ \isaconst{zf{\isacharunderscore}{\kern0pt}syntax{\isachardot}{\kern0pt}zf{\isacharunderscore}{\kern0pt}inf}\ {\isasymlbrace}\isaconst{roNot}{\isasymrbrace}\ {\isasymlbrace}\isaconst{roOr}{\isasymrbrace}\ {\isasymlbrace}\isaconst{roEq}{\isasymrbrace}\ {\isadigit{1}}{\isadigit{0}}\ {\isadigit{1}}{\isadigit{1}}{\isacharparenright}{\kern0pt}\ \isavar{wac}{\isacharparenright}{\kern0pt}\ \isavar{P}{\isacharsemicolon}{\kern0pt}\ \isaconst{zf{\isacharunderscore}{\kern0pt}syntax{\isachardot}{\kern0pt}zz{\isacharunderscore}{\kern0pt}zwf{\isacharunderscore}{\kern0pt}prf}\ {\isasymlbrace}\isaconst{roNot}{\isasymrbrace}\ {\isasymlbrace}\isaconst{roOr}{\isasymrbrace}\ {\isasymlbrace}\isaconst{roEq}{\isasymrbrace}\ {\isadigit{1}}{\isadigit{0}}\ {\isadigit{1}}{\isadigit{1}}\ \isavar{P}{\isacharsemicolon}{\kern0pt}\ \isavar{P}\ {\isasymC}{\isasymlbrakk}{\isacharbraceleft}{\kern0pt}{\isacharbar}{\kern0pt}{\isacharbar}{\kern0pt}{\isacharbraceright}{\kern0pt}\ {\isasymturnstile}\ \isactrlbold {\isasymnot}\isactrlbold v\isactrlsub {\isadigit{0}}\ \isactrlbold {\isacharequal}{\kern0pt}\ \isactrlbold v\isactrlsub {\isadigit{0}}{\isasymrbrakk}{\isasymrbrakk}\ {\isasymLongrightarrow}\ \isaconst{gzf{\isacharunderscore}{\kern0pt}ent}\ \isavar{gp}\ {\isacharbraceleft}{\kern0pt}{\isacharbar}{\kern0pt}{\isacharbar}{\kern0pt}{\isacharbraceright}{\kern0pt}\ {\isacharparenleft}{\kern0pt}\isactrlbold {\isadigit{0}}\ \isactrlbold {\isacharequal}{\kern0pt}\ \isactrlbold {\isadigit{1}}{\isacharparenright}{\kern0pt}}%
}%
\SNIP{Hybrids-Paper-Statements:thm:gxh-simulation+1-0}{%
\isakeywordONE{thm}\isamarkupfalse%
\ gxh{\isacharunderscore}{\kern0pt}simulation%
\isanewline%
}%
\SNIP{Hybrids-Paper-Statements:thm:gxh-simulation+1-1}{%
\isa{\isaconst{gxh{\isacharunderscore}{\kern0pt}hil}\ \isavar{AxS}\ \isavar{X}\ \isavar{ar}\ \isavar{a}\ {\isasymLongrightarrow}\ {\isasymexists}\isabound{P}{\isachardot}{\kern0pt}\ \isaconst{prf{\isacharunderscore}{\kern0pt}derives{\isachardot}{\kern0pt}proves}\ {\isacharparenleft}{\kern0pt}\isaconst{gx{\isacharunderscore}{\kern0pt}zder}\ {\isacharparenleft}{\kern0pt}{\isasymlambda}{\isacharunderscore}{\kern0pt}{\isachardot}{\kern0pt}\ \isaconst{True}{\isacharparenright}{\kern0pt}\ \isavar{AxS}{\isacharparenright}{\kern0pt}\ \isabound{P}\ {\isacharbraceleft}{\kern0pt}{\isacharbar}{\kern0pt}{\isacharbar}{\kern0pt}{\isacharbraceright}{\kern0pt}\ \isavar{a}\ {\isasymand}\ \isaconst{zf{\isacharunderscore}{\kern0pt}syntax{\isachardot}{\kern0pt}zz{\isacharunderscore}{\kern0pt}xwf{\isacharunderscore}{\kern0pt}prf}\ {\isasymlbrace}\isaconst{roNot}{\isasymrbrace}\ {\isasymlbrace}\isaconst{roOr}{\isasymrbrace}\ {\isasymlbrace}\isaconst{roEq}{\isasymrbrace}\ {\isadigit{1}}{\isadigit{0}}\ {\isadigit{1}}{\isadigit{1}}\ \isavar{X}\ \isavar{ar}\ \isabound{P}}%
}%
\SNIP{Hybrids-Paper-Statements:thm:gxh-contra-simulation+1-0}{%
\isakeywordONE{thm}\isamarkupfalse%
\ gxh{\isacharunderscore}{\kern0pt}contra{\isacharunderscore}{\kern0pt}simulation%
\isanewline%
}%
\SNIP{Hybrids-Paper-Statements:thm:gxh-contra-simulation+1-1}{%
\isa{\isaconst{gxh{\isacharunderscore}{\kern0pt}incons}\ \isavar{AxS}\ \isavar{X}\ \isavar{ar}\ {\isasymLongrightarrow}\ {\isasymexists}\isabound{P}{\isachardot}{\kern0pt}\ \isaconst{prf{\isacharunderscore}{\kern0pt}derives{\isachardot}{\kern0pt}proves}\ {\isacharparenleft}{\kern0pt}\isaconst{gx{\isacharunderscore}{\kern0pt}zder}\ {\isacharparenleft}{\kern0pt}{\isasymlambda}{\isacharunderscore}{\kern0pt}{\isachardot}{\kern0pt}\ \isaconst{True}{\isacharparenright}{\kern0pt}\ \isavar{AxS}{\isacharparenright}{\kern0pt}\ \isabound{P}\ {\isacharbraceleft}{\kern0pt}{\isacharbar}{\kern0pt}{\isacharbar}{\kern0pt}{\isacharbraceright}{\kern0pt}\ {\isacharparenleft}{\kern0pt}\isactrlbold {\isasymnot}\isactrlbold v\isactrlsub {\isadigit{0}}\ \isactrlbold {\isacharequal}{\kern0pt}\ \isactrlbold v\isactrlsub {\isadigit{0}}{\isacharparenright}{\kern0pt}\ {\isasymand}\ \isaconst{zf{\isacharunderscore}{\kern0pt}syntax{\isachardot}{\kern0pt}zz{\isacharunderscore}{\kern0pt}xwf{\isacharunderscore}{\kern0pt}prf}\ {\isasymlbrace}\isaconst{roNot}{\isasymrbrace}\ {\isasymlbrace}\isaconst{roOr}{\isasymrbrace}\ {\isasymlbrace}\isaconst{roEq}{\isasymrbrace}\ {\isadigit{1}}{\isadigit{0}}\ {\isadigit{1}}{\isadigit{1}}\ \isavar{X}\ \isavar{ar}\ \isabound{P}}%
}%
\SNIP{Hybrids-Paper-Statements:thm:gzf-fin-consistent+1-0}{%
\isakeywordONE{thm}\isamarkupfalse%
\ gzf{\isacharunderscore}{\kern0pt}fin{\isacharunderscore}{\kern0pt}consistent%
\isanewline%
}%
\SNIP{Hybrids-Paper-Statements:thm:gzf-fin-consistent+1-1}{%
\isa{\isaconst{PInf}\ {\isasymnotin}\ \isavar{gp}\ {\isasymLongrightarrow}\ {\isasymnot}\ \isaconst{gzf{\isacharunderscore}{\kern0pt}ent}\ \isavar{gp}\ {\isacharbraceleft}{\kern0pt}{\isacharbar}{\kern0pt}{\isacharbar}{\kern0pt}{\isacharbraceright}{\kern0pt}\ {\isacharparenleft}{\kern0pt}\isactrlbold {\isadigit{0}}\ \isactrlbold {\isacharequal}{\kern0pt}\ \isactrlbold {\isadigit{1}}{\isacharparenright}{\kern0pt}}%
}%
\SNIP{Hybrids-Paper-Statements:thm:zf-fin-wf-consistent+1-0}{%
\isakeywordONE{thm}\isamarkupfalse%
\ zf{\isacharunderscore}{\kern0pt}fin{\isacharunderscore}{\kern0pt}wf{\isacharunderscore}{\kern0pt}consistent%
\isanewline%
}%
\SNIP{Hybrids-Paper-Statements:thm:zf-fin-wf-consistent+1-1}{%
\isa{{\isasymnexists}\isabound{P}{\isachardot}{\kern0pt}\ \isaconst{prf{\isacharunderscore}{\kern0pt}derives{\isachardot}{\kern0pt}valid}\ {\isacharparenleft}{\kern0pt}\isaconst{gz{\isacharunderscore}{\kern0pt}zder}\ {\isacharparenleft}{\kern0pt}{\isasymlambda}{\isacharunderscore}{\kern0pt}{\isachardot}{\kern0pt}\ \isaconst{True}{\isacharparenright}{\kern0pt}\ {\isacharparenleft}{\kern0pt}{\isasymlambda}\isabound{c}{\isachardot}{\kern0pt}\ \isabound{c}\ {\isasymnoteq}\ \isaconst{zf{\isacharunderscore}{\kern0pt}syntax{\isachardot}{\kern0pt}zf{\isacharunderscore}{\kern0pt}inf}\ {\isasymlbrace}\isaconst{roNot}{\isasymrbrace}\ {\isasymlbrace}\isaconst{roOr}{\isasymrbrace}\ {\isasymlbrace}\isaconst{roEq}{\isasymrbrace}\ {\isadigit{1}}{\isadigit{0}}\ {\isadigit{1}}{\isadigit{1}}{\isacharparenright}{\kern0pt}\ \isavar{wac}{\isacharparenright}{\kern0pt}\ \isabound{P}\ {\isasymand}\ \isaconst{zf{\isacharunderscore}{\kern0pt}syntax{\isachardot}{\kern0pt}zz{\isacharunderscore}{\kern0pt}zwf{\isacharunderscore}{\kern0pt}prf}\ {\isasymlbrace}\isaconst{roNot}{\isasymrbrace}\ {\isasymlbrace}\isaconst{roOr}{\isasymrbrace}\ {\isasymlbrace}\isaconst{roEq}{\isasymrbrace}\ {\isadigit{1}}{\isadigit{0}}\ {\isadigit{1}}{\isadigit{1}}\ \isabound{P}\ {\isasymand}\ \isabound{P}\ {\isasymC}{\isasymlbrakk}{\isacharbraceleft}{\kern0pt}{\isacharbar}{\kern0pt}{\isacharbar}{\kern0pt}{\isacharbraceright}{\kern0pt}\ {\isasymturnstile}\ \isactrlbold {\isasymnot}\isactrlbold v\isactrlsub {\isadigit{0}}\ \isactrlbold {\isacharequal}{\kern0pt}\ \isactrlbold v\isactrlsub {\isadigit{0}}{\isasymrbrakk}}%
}%
\SNIP{Hybrids-Paper-Statements:thm:cz-zf-transfer-internalS+1-0}{%
\isakeywordONE{thm}\isamarkupfalse%
\ cz{\isacharunderscore}{\kern0pt}zf{\isacharunderscore}{\kern0pt}transfer{\isacharunderscore}{\kern0pt}internalS%
\isanewline%
}%
\SNIP{Hybrids-Paper-Statements:thm:cz-zf-transfer-internalS+1-1}{%
\isa{{\isasymlbrakk}\isaconst{PNind}\ {\isasymin}\ \isavar{gp}{\isacharsemicolon}{\kern0pt}\ \isaconst{PSati}\ {\isasymin}\ \isavar{gp}{\isacharsemicolon}{\kern0pt}\ \isaconst{PInf}\ {\isasymin}\ \isavar{gp}{\isacharsemicolon}{\kern0pt}\ \isaconst{prf{\isacharunderscore}{\kern0pt}derives{\isachardot}{\kern0pt}valid}\ {\isacharparenleft}{\kern0pt}\isaconst{zf{\isacharunderscore}{\kern0pt}syntax{\isachardot}{\kern0pt}derives}\ {\isasymlbrace}\isaconst{roNot}{\isasymrbrace}\ {\isasymlbrace}\isaconst{roOr}{\isasymrbrace}\ {\isasymlbrace}\isaconst{roEq}{\isasymrbrace}\ {\isadigit{1}}{\isadigit{0}}\ {\isadigit{1}}{\isadigit{1}}\ \isavar{wac}{\isacharparenright}{\kern0pt}\ \isavar{P}{\isacharsemicolon}{\kern0pt}\ \isaconst{zf{\isacharunderscore}{\kern0pt}syntax{\isachardot}{\kern0pt}zz{\isacharunderscore}{\kern0pt}zwf{\isacharunderscore}{\kern0pt}prf}\ {\isasymlbrace}\isaconst{roNot}{\isasymrbrace}\ {\isasymlbrace}\isaconst{roOr}{\isasymrbrace}\ {\isasymlbrace}\isaconst{roEq}{\isasymrbrace}\ {\isadigit{1}}{\isadigit{0}}\ {\isadigit{1}}{\isadigit{1}}\ \isavar{P}{\isacharsemicolon}{\kern0pt}\ \isavar{P}\ {\isasymC}{\isasymlbrakk}{\isacharbraceleft}{\kern0pt}{\isacharbar}{\kern0pt}{\isacharbar}{\kern0pt}{\isacharbraceright}{\kern0pt}\ {\isasymturnstile}\ \isactrlbold {\isasymnot}\isactrlbold v\isactrlsub {\isadigit{0}}\ \isactrlbold {\isacharequal}{\kern0pt}\ \isactrlbold v\isactrlsub {\isadigit{0}}{\isasymrbrakk}{\isasymrbrakk}\ {\isasymLongrightarrow}\ \isaconst{gzf{\isacharunderscore}{\kern0pt}ent}\ \isavar{gp}\ {\isacharbraceleft}{\kern0pt}{\isacharbar}{\kern0pt}{\isacharbar}{\kern0pt}{\isacharbraceright}{\kern0pt}\ {\isacharparenleft}{\kern0pt}\isactrlbold {\isadigit{0}}\ \isactrlbold {\isacharequal}{\kern0pt}\ \isactrlbold {\isadigit{1}}{\isacharparenright}{\kern0pt}}%
}%
\SNIP{Hybrids-Paper-Statements:thm:tc-SC-consistency-transfer+1-0}{%
\isakeywordONE{thm}\isamarkupfalse%
\ tc{\isacharunderscore}{\kern0pt}SC{\isacharunderscore}{\kern0pt}consistency{\isacharunderscore}{\kern0pt}transfer%
\isanewline%
}%
\SNIP{Hybrids-Paper-Statements:thm:tc-SC-consistency-transfer+1-1}{%
\isa{{\isasymlbrakk}\isaconst{PSati}\ {\isasymin}\ \isavar{gp}{\isacharsemicolon}{\kern0pt}\ \isaconst{PInf}\ {\isasymin}\ \isavar{gp}{\isacharsemicolon}{\kern0pt}\ \isaconst{PFound}\ {\isasymin}\ \isavar{gp}{\isacharsemicolon}{\kern0pt}\ \isaconst{prf{\isacharunderscore}{\kern0pt}derives{\isachardot}{\kern0pt}valid}\ {\isacharparenleft}{\kern0pt}\isaconst{gx{\isacharunderscore}{\kern0pt}zder}\ {\isacharparenleft}{\kern0pt}{\isasymlambda}{\isacharunderscore}{\kern0pt}{\isachardot}{\kern0pt}\ \isaconst{True}{\isacharparenright}{\kern0pt}\ {\isacharparenleft}{\kern0pt}{\isasymlambda}\isabound{c}{\isachardot}{\kern0pt}\ \isaconst{zf{\isacharunderscore}{\kern0pt}syntax{\isachardot}{\kern0pt}zf{\isacharunderscore}{\kern0pt}axiom}\ {\isasymlbrace}\isaconst{roNot}{\isasymrbrace}\ {\isasymlbrace}\isaconst{roOr}{\isasymrbrace}\ {\isasymlbrace}\isaconst{roEq}{\isasymrbrace}\ {\isadigit{1}}{\isadigit{0}}\ {\isadigit{1}}{\isadigit{1}}\ \isavar{wac}\ \isabound{c}\ {\isasymor}\ \isaconst{tcAx}\ \isabound{c}{\isacharparenright}{\kern0pt}{\isacharparenright}{\kern0pt}\ \isavar{P}{\isacharsemicolon}{\kern0pt}\ \isaconst{zf{\isacharunderscore}{\kern0pt}syntax{\isachardot}{\kern0pt}zz{\isacharunderscore}{\kern0pt}xwf{\isacharunderscore}{\kern0pt}prf}\ {\isasymlbrace}\isaconst{roNot}{\isasymrbrace}\ {\isasymlbrace}\isaconst{roOr}{\isasymrbrace}\ {\isasymlbrace}\isaconst{roEq}{\isasymrbrace}\ {\isadigit{1}}{\isadigit{0}}\ {\isadigit{1}}{\isadigit{1}}\ {\isacharbraceleft}{\kern0pt}{\isadigit{2}}{\isadigit{4}}{\isacharbraceright}{\kern0pt}\ {\isacharparenleft}{\kern0pt}{\isasymlambda}{\isacharunderscore}{\kern0pt}{\isachardot}{\kern0pt}\ {\isadigit{2}}{\isacharparenright}{\kern0pt}\ \isavar{P}{\isacharsemicolon}{\kern0pt}\ \isavar{P}\ {\isasymC}{\isasymlbrakk}{\isacharbraceleft}{\kern0pt}{\isacharbar}{\kern0pt}{\isacharbar}{\kern0pt}{\isacharbraceright}{\kern0pt}\ {\isasymturnstile}\ \isactrlbold {\isasymnot}\isactrlbold v\isactrlsub {\isadigit{0}}\ \isactrlbold {\isacharequal}{\kern0pt}\ \isactrlbold v\isactrlsub {\isadigit{0}}{\isasymrbrakk}{\isasymrbrakk}\ {\isasymLongrightarrow}\ \isaconst{gzf{\isacharunderscore}{\kern0pt}ent}\ \isavar{gp}\ {\isacharbraceleft}{\kern0pt}{\isacharbar}{\kern0pt}{\isacharbar}{\kern0pt}{\isacharbraceright}{\kern0pt}\ {\isacharparenleft}{\kern0pt}\isactrlbold {\isadigit{0}}\ \isactrlbold {\isacharequal}{\kern0pt}\ \isactrlbold {\isadigit{1}}{\isacharparenright}{\kern0pt}}%
}%
\SNIP{Hybrids-Paper-Statements:thm:tu-truth-consistency-transfer+1-0}{%
\isakeywordONE{thm}\isamarkupfalse%
\ tu{\isacharunderscore}{\kern0pt}truth{\isacharunderscore}{\kern0pt}consistency{\isacharunderscore}{\kern0pt}transfer%
\isanewline%
}%
\SNIP{Hybrids-Paper-Statements:thm:tu-truth-consistency-transfer+1-1}{%
\isa{{\isasymlbrakk}\isaconst{PSati}\ {\isasymin}\ \isavar{gp}{\isacharsemicolon}{\kern0pt}\ \isaconst{PInf}\ {\isasymin}\ \isavar{gp}{\isacharsemicolon}{\kern0pt}\ \isaconst{PFound}\ {\isasymin}\ \isavar{gp}{\isacharsemicolon}{\kern0pt}\ \isaconst{prf{\isacharunderscore}{\kern0pt}derives{\isachardot}{\kern0pt}valid}\ {\isacharparenleft}{\kern0pt}\isaconst{gx{\isacharunderscore}{\kern0pt}zder}\ {\isacharparenleft}{\kern0pt}{\isasymlambda}{\isacharunderscore}{\kern0pt}{\isachardot}{\kern0pt}\ \isaconst{True}{\isacharparenright}{\kern0pt}\ {\isacharparenleft}{\kern0pt}{\isasymlambda}\isabound{c}{\isachardot}{\kern0pt}\ \isaconst{zf{\isacharunderscore}{\kern0pt}syntax{\isachardot}{\kern0pt}zf{\isacharunderscore}{\kern0pt}axiom}\ {\isasymlbrace}\isaconst{roNot}{\isasymrbrace}\ {\isasymlbrace}\isaconst{roOr}{\isasymrbrace}\ {\isasymlbrace}\isaconst{roEq}{\isasymrbrace}\ {\isadigit{1}}{\isadigit{0}}\ {\isadigit{1}}{\isadigit{1}}\ \isavar{wac}\ \isabound{c}\ {\isasymor}\ \isaconst{tuAx}\ \isabound{c}{\isacharparenright}{\kern0pt}{\isacharparenright}{\kern0pt}\ \isavar{P}{\isacharsemicolon}{\kern0pt}\ \isaconst{zf{\isacharunderscore}{\kern0pt}syntax{\isachardot}{\kern0pt}zz{\isacharunderscore}{\kern0pt}xwf{\isacharunderscore}{\kern0pt}prf}\ {\isasymlbrace}\isaconst{roNot}{\isasymrbrace}\ {\isasymlbrace}\isaconst{roOr}{\isasymrbrace}\ {\isasymlbrace}\isaconst{roEq}{\isasymrbrace}\ {\isadigit{1}}{\isadigit{0}}\ {\isadigit{1}}{\isadigit{1}}\ {\isacharbraceleft}{\kern0pt}{\isadigit{2}}{\isadigit{5}}{\isacharbraceright}{\kern0pt}\ {\isacharparenleft}{\kern0pt}{\isasymlambda}{\isacharunderscore}{\kern0pt}{\isachardot}{\kern0pt}\ {\isadigit{1}}{\isacharparenright}{\kern0pt}\ \isavar{P}{\isacharsemicolon}{\kern0pt}\ \isavar{P}\ {\isasymC}{\isasymlbrakk}{\isacharbraceleft}{\kern0pt}{\isacharbar}{\kern0pt}{\isacharbar}{\kern0pt}{\isacharbraceright}{\kern0pt}\ {\isasymturnstile}\ \isactrlbold {\isasymnot}\isactrlbold v\isactrlsub {\isadigit{0}}\ \isactrlbold {\isacharequal}{\kern0pt}\ \isactrlbold v\isactrlsub {\isadigit{0}}{\isasymrbrakk}{\isasymrbrakk}\ {\isasymLongrightarrow}\ \isaconst{gzf{\isacharunderscore}{\kern0pt}ent}\ \isavar{gp}\ {\isacharbraceleft}{\kern0pt}{\isacharbar}{\kern0pt}{\isacharbar}{\kern0pt}{\isacharbraceright}{\kern0pt}\ {\isacharparenleft}{\kern0pt}\isactrlbold {\isadigit{0}}\ \isactrlbold {\isacharequal}{\kern0pt}\ \isactrlbold {\isadigit{1}}{\isacharparenright}{\kern0pt}}%
}%
\SNIP{Hybrids-Paper-Statements:thm:gml-sets-rel-consistent+1-0}{%
\isakeywordONE{thm}\isamarkupfalse%
\ gml{\isacharunderscore}{\kern0pt}sets{\isacharunderscore}{\kern0pt}rel{\isacharunderscore}{\kern0pt}consistent%
\isanewline%
}%
\SNIP{Hybrids-Paper-Statements:thm:gml-sets-rel-consistent+1-1}{%
\isa{{\isasymnot}\ \isaconst{gzf{\isacharunderscore}{\kern0pt}ent}\ {\isacharbraceleft}{\kern0pt}\isaconst{PInf}{\isacharbraceright}{\kern0pt}\ {\isacharbraceleft}{\kern0pt}{\isacharbar}{\kern0pt}{\isacharbar}{\kern0pt}{\isacharbraceright}{\kern0pt}\ {\isacharparenleft}{\kern0pt}\isactrlbold {\isadigit{0}}\ \isactrlbold {\isacharequal}{\kern0pt}\ \isactrlbold {\isadigit{1}}{\isacharparenright}{\kern0pt}\ {\isasymLongrightarrow}\ {\isasymnot}\ \isaconst{gml{\isacharunderscore}{\kern0pt}der}\ {\isacharparenleft}{\kern0pt}\isaconst{JEl}\ {\isacharbrackleft}{\kern0pt}{\isacharbrackright}{\kern0pt}\ \isavar{c}\ {\isacharparenleft}{\kern0pt}\isaconst{gmlFin}\ {\isadigit{0}}{\isacharparenright}{\kern0pt}{\isacharparenright}{\kern0pt}\isasep\isanewline%
}%
\SNIP{Hybrids-Paper-Statements:thm:gml-sets-rel-consistent+1-2}{%
{\isasymnot}\ \isaconst{gzf{\isacharunderscore}{\kern0pt}ent}\ {\isacharbraceleft}{\kern0pt}\isaconst{PInf}{\isacharbraceright}{\kern0pt}\ {\isacharbraceleft}{\kern0pt}{\isacharbar}{\kern0pt}{\isacharbar}{\kern0pt}{\isacharbraceright}{\kern0pt}\ {\isacharparenleft}{\kern0pt}\isactrlbold {\isadigit{0}}\ \isactrlbold {\isacharequal}{\kern0pt}\ \isactrlbold {\isadigit{1}}{\isacharparenright}{\kern0pt}\ {\isasymLongrightarrow}\ {\isasymnot}\ \isaconst{gml{\isacharunderscore}{\kern0pt}der}\ {\isacharparenleft}{\kern0pt}\isaconst{JElEq}\ {\isacharbrackleft}{\kern0pt}{\isacharbrackright}{\kern0pt}\ \isaconst{gmlZero}\ {\isacharparenleft}{\kern0pt}\isaconst{gmlSuc}\ \isaconst{gmlZero}{\isacharparenright}{\kern0pt}\ \isaconst{gmlNat}{\isacharparenright}{\kern0pt}}%
}%
\SNIP{Hybrids-Paper-Statements:thm:gml-fin0-ent+1-0}{%
\isakeywordONE{thm}\isamarkupfalse%
\ gml{\isacharunderscore}{\kern0pt}fin{\isadigit{0}}{\isacharunderscore}{\kern0pt}ent%
\isanewline%
}%
\SNIP{Hybrids-Paper-Statements:thm:gml-fin0-ent+1-1}{%
\isa{{\isasymlbrakk}\isaconst{PInf}\ {\isasymin}\ \isavar{gp}{\isacharsemicolon}{\kern0pt}\ \isaconst{gml{\isacharunderscore}{\kern0pt}der}\ {\isacharparenleft}{\kern0pt}\isaconst{JEl}\ {\isacharbrackleft}{\kern0pt}{\isacharbrackright}{\kern0pt}\ \isavar{c}\ {\isacharparenleft}{\kern0pt}\isaconst{gmlFin}\ {\isadigit{0}}{\isacharparenright}{\kern0pt}{\isacharparenright}{\kern0pt}{\isasymrbrakk}\ {\isasymLongrightarrow}\ \isaconst{gzf{\isacharunderscore}{\kern0pt}ent}\ \isavar{gp}\ {\isacharbraceleft}{\kern0pt}{\isacharbar}{\kern0pt}{\isacharbar}{\kern0pt}{\isacharbraceright}{\kern0pt}\ {\isacharparenleft}{\kern0pt}\isactrlbold {\isadigit{0}}\ \isactrlbold {\isacharequal}{\kern0pt}\ \isactrlbold {\isadigit{1}}{\isacharparenright}{\kern0pt}}%
}%
\SNIP{Hybrids-Paper-Statements:thm:gml-01-ent+1-0}{%
\isakeywordONE{thm}\isamarkupfalse%
\ gml{\isacharunderscore}{\kern0pt}{\isadigit{0}}{\isadigit{1}}{\isacharunderscore}{\kern0pt}ent%
\isanewline%
}%
\SNIP{Hybrids-Paper-Statements:thm:gml-01-ent+1-1}{%
\isa{{\isasymlbrakk}\isaconst{PInf}\ {\isasymin}\ \isavar{gp}{\isacharsemicolon}{\kern0pt}\ \isaconst{gml{\isacharunderscore}{\kern0pt}der}\ {\isacharparenleft}{\kern0pt}\isaconst{JElEq}\ {\isacharbrackleft}{\kern0pt}{\isacharbrackright}{\kern0pt}\ \isaconst{gmlZero}\ {\isacharparenleft}{\kern0pt}\isaconst{gmlSuc}\ \isaconst{gmlZero}{\isacharparenright}{\kern0pt}\ \isaconst{gmlNat}{\isacharparenright}{\kern0pt}{\isasymrbrakk}\ {\isasymLongrightarrow}\ \isaconst{gzf{\isacharunderscore}{\kern0pt}ent}\ \isavar{gp}\ {\isacharbraceleft}{\kern0pt}{\isacharbar}{\kern0pt}{\isacharbar}{\kern0pt}{\isacharbraceright}{\kern0pt}\ {\isacharparenleft}{\kern0pt}\isactrlbold {\isadigit{0}}\ \isactrlbold {\isacharequal}{\kern0pt}\ \isactrlbold {\isadigit{1}}{\isacharparenright}{\kern0pt}}%
}%
\SNIP{Hybrids-Paper-Statements:thm:gtg-ax+1-0}{%
\isakeywordONE{thm}\isamarkupfalse%
\ gtg{\isacharunderscore}{\kern0pt}ax{\isachardot}{\kern0pt}simps%
\isanewline%
}%
\SNIP{Hybrids-Paper-Statements:thm:gtg-ax+1-1}{%
\isa{\isaconst{gtg{\isacharunderscore}{\kern0pt}ax}\ {\isacharparenleft}{\kern0pt}\isaconst{TwN}\ {\isadigit{0}}{\isacharparenright}{\kern0pt}\ {\isacharequal}{\kern0pt}\ {\isacharbraceleft}{\kern0pt}{\isacharbar}{\kern0pt}{\isacharbar}{\kern0pt}{\isacharbraceright}{\kern0pt}\isasep\isanewline%
}%
\SNIP{Hybrids-Paper-Statements:thm:gtg-ax+1-2}{%
\isaconst{gtg{\isacharunderscore}{\kern0pt}ax}\ {\isacharparenleft}{\kern0pt}\isaconst{TwN}\ {\isacharparenleft}{\kern0pt}\isaconst{Suc}\ \isavar{k}{\isacharparenright}{\kern0pt}{\isacharparenright}{\kern0pt}\ {\isacharequal}{\kern0pt}\ {\isacharbraceleft}{\kern0pt}{\isacharbar}{\kern0pt}\isaconst{gset{\isacharunderscore}{\kern0pt}ops{\isachardot}{\kern0pt}gtg{\isacharunderscore}{\kern0pt}T}\ \isaconst{gzEq}\ \isaconst{gzMem}\ \isaconst{gzAll}\ \isavar{k}{\isacharbar}{\kern0pt}{\isacharbraceright}{\kern0pt}\isasep\isanewline%
}%
\SNIP{Hybrids-Paper-Statements:thm:gtg-ax+1-3}{%
\isaconst{gtg{\isacharunderscore}{\kern0pt}ax}\ \isaconst{TwA}\ {\isacharequal}{\kern0pt}\ {\isacharbraceleft}{\kern0pt}{\isacharbar}{\kern0pt}\isaconst{gset{\isacharunderscore}{\kern0pt}ops{\isachardot}{\kern0pt}gtg{\isacharunderscore}{\kern0pt}A}\ \isaconst{gzEq}\ \isaconst{gzMem}\ \isaconst{gzAll}{\isacharbar}{\kern0pt}{\isacharbraceright}{\kern0pt}}%
}%
\SNIP{Hybrids-Paper-Statements:thm:gtg-ent-def+1-0}{%
\isakeywordONE{thm}\isamarkupfalse%
\ gtg{\isacharunderscore}{\kern0pt}ent{\isacharunderscore}{\kern0pt}def%
\isanewline%
}%
\SNIP{Hybrids-Paper-Statements:thm:gtg-ent-def+1-1}{%
\isa{\isaconst{gtg{\isacharunderscore}{\kern0pt}ent}\ \isavar{gp}\ \isavar{lv}\ {\isasymequiv}\ \isaconst{gtg{\isacharunderscore}{\kern0pt}sh}\ {\isacharparenleft}{\kern0pt}\isaconst{gtg{\isacharunderscore}{\kern0pt}ax}\ \isavar{lv}{\isacharparenright}{\kern0pt}\ {\isacharparenleft}{\kern0pt}\isaconst{gzf{\isacharunderscore}{\kern0pt}ent}\ \isavar{gp}{\isacharparenright}{\kern0pt}}%
}%
\SNIP{Hybrids-Paper-Statements:thm:gtg-ent-iff+1-0}{%
\isakeywordONE{thm}\isamarkupfalse%
\ gtg{\isacharunderscore}{\kern0pt}ent{\isacharunderscore}{\kern0pt}iff%
\isanewline%
}%
\SNIP{Hybrids-Paper-Statements:thm:gtg-ent-iff+1-1}{%
\isa{\isaconst{gtg{\isacharunderscore}{\kern0pt}ent}\ \isavar{gp}\ \isavar{lv}\ \isavar{{\isasymGamma}}\ \isavar{c}\ {\isacharequal}{\kern0pt}\ \isaconst{gzf{\isacharunderscore}{\kern0pt}ent}\ \isavar{gp}\ {\isacharparenleft}{\kern0pt}\isaconst{gtg{\isacharunderscore}{\kern0pt}ax}\ \isavar{lv}\ {\isacharbar}{\kern0pt}{\isasymunion}{\isacharbar}{\kern0pt}\ \isavar{{\isasymGamma}}{\isacharparenright}{\kern0pt}\ \isavar{c}}%
}%
\SNIP{Hybrids-Paper-Statements:thm:gtg-zero-eq+1-0}{%
\isakeywordONE{thm}\isamarkupfalse%
\ gtg{\isacharunderscore}{\kern0pt}zero{\isacharunderscore}{\kern0pt}eq%
\isanewline%
}%
\SNIP{Hybrids-Paper-Statements:thm:gtg-zero-eq+1-1}{%
\isa{\isaconst{gtg{\isacharunderscore}{\kern0pt}ent}\ \isavar{gp}\ {\isacharparenleft}{\kern0pt}\isaconst{TwN}\ {\isadigit{0}}{\isacharparenright}{\kern0pt}\ {\isacharequal}{\kern0pt}\ \isaconst{gzf{\isacharunderscore}{\kern0pt}ent}\ \isavar{gp}}%
}%
\SNIP{Hybrids-Paper-Statements:thm:gtg-of-gzf+1-0}{%
\isakeywordONE{thm}\isamarkupfalse%
\ gtg{\isacharunderscore}{\kern0pt}of{\isacharunderscore}{\kern0pt}gzf%
\isanewline%
}%
\SNIP{Hybrids-Paper-Statements:thm:gtg-of-gzf+1-1}{%
\isa{\isaconst{gzf{\isacharunderscore}{\kern0pt}ent}\ \isavar{gp}\ \isavar{{\isasymGamma}}\ \isavar{c}\ {\isasymLongrightarrow}\ \isaconst{gtg{\isacharunderscore}{\kern0pt}ent}\ \isavar{gp}\ \isavar{lv}\ \isavar{{\isasymGamma}}\ \isavar{c}}%
}%
\SNIP{Hybrids-Paper-Statements:thm:gtg-mono+1-0}{%
\isakeywordONE{thm}\isamarkupfalse%
\ gtg{\isacharunderscore}{\kern0pt}mono%
\isanewline%
}%
\SNIP{Hybrids-Paper-Statements:thm:gtg-mono+1-1}{%
\isa{{\isasymlbrakk}\isaconst{gtg{\isacharunderscore}{\kern0pt}le}\ \isavar{lv}\ \isavar{lv{\isacharprime}{\kern0pt}}{\isacharsemicolon}{\kern0pt}\ \isaconst{gzf{\isacharunderscore}{\kern0pt}le}\ \isavar{gp}\ \isavar{gq}{\isacharsemicolon}{\kern0pt}\ \isaconst{gtg{\isacharunderscore}{\kern0pt}ent}\ \isavar{gp}\ \isavar{lv}\ \isavar{{\isasymGamma}}\ \isavar{c}{\isasymrbrakk}\ {\isasymLongrightarrow}\ \isaconst{gtg{\isacharunderscore}{\kern0pt}ent}\ \isavar{gq}\ \isavar{lv{\isacharprime}{\kern0pt}}\ \isavar{{\isasymGamma}}\ \isavar{c}}%
}%
\SNIP{Hybrids-Paper-Statements:thm:gtg-consistent-N+1-0}{%
\isakeywordONE{thm}\isamarkupfalse%
\ gtg{\isacharunderscore}{\kern0pt}consistent{\isacharunderscore}{\kern0pt}N%
\isanewline%
}%
\SNIP{Hybrids-Paper-Statements:thm:gtg-consistent-N+1-1}{%
\isa{\isaconst{gtg{\isacharunderscore}{\kern0pt}modelN}\ \isavar{mem}\ \isavar{memp}\ \isavar{mpair}\ \isavar{muni}\ \isavar{mpow}\ \isavar{mrep}\ \isavar{msep}\ \isavar{momg}\ \isavar{mch}\ \isavar{gzh}\ \isavar{gzv}\ \isavar{n}\ {\isasymLongrightarrow}\ {\isasymnot}\ \isaconst{gtg{\isacharunderscore}{\kern0pt}ent}\ \isavar{gp}\ {\isacharparenleft}{\kern0pt}\isaconst{TwN}\ \isavar{n}{\isacharparenright}{\kern0pt}\ {\isacharbraceleft}{\kern0pt}{\isacharbar}{\kern0pt}{\isacharbar}{\kern0pt}{\isacharbraceright}{\kern0pt}\ {\isacharparenleft}{\kern0pt}\isactrlbold {\isadigit{0}}\ \isactrlbold {\isacharequal}{\kern0pt}\ \isactrlbold {\isadigit{1}}{\isacharparenright}{\kern0pt}}%
}%
\SNIP{Hybrids-Paper-Statements:thm:gtg-consistent-A+1-0}{%
\isakeywordONE{thm}\isamarkupfalse%
\ gtg{\isacharunderscore}{\kern0pt}consistent{\isacharunderscore}{\kern0pt}A%
\isanewline%
}%
\SNIP{Hybrids-Paper-Statements:thm:gtg-consistent-A+1-1}{%
\isa{\isaconst{gtg{\isacharunderscore}{\kern0pt}modelA}\ \isavar{mem}\ \isavar{memp}\ \isavar{mpair}\ \isavar{muni}\ \isavar{mpow}\ \isavar{mrep}\ \isavar{msep}\ \isavar{momg}\ \isavar{mch}\ \isavar{gzh}\ \isavar{gzv}\ {\isasymLongrightarrow}\ {\isasymnot}\ \isaconst{gtg{\isacharunderscore}{\kern0pt}ent}\ \isavar{gp}\ \isavar{lv}\ {\isacharbraceleft}{\kern0pt}{\isacharbar}{\kern0pt}{\isacharbar}{\kern0pt}{\isacharbraceright}{\kern0pt}\ {\isacharparenleft}{\kern0pt}\isactrlbold {\isadigit{0}}\ \isactrlbold {\isacharequal}{\kern0pt}\ \isactrlbold {\isadigit{1}}{\isacharparenright}{\kern0pt}}%
}%
\SNIP{Hybrids-Paper-Statements:thm:gtg-zero-fin-consistent+1-0}{%
\isakeywordONE{thm}\isamarkupfalse%
\ gtg{\isacharunderscore}{\kern0pt}zero{\isacharunderscore}{\kern0pt}fin{\isacharunderscore}{\kern0pt}consistent%
\isanewline%
}%
\SNIP{Hybrids-Paper-Statements:thm:gtg-zero-fin-consistent+1-1}{%
\isa{\isaconst{PInf}\ {\isasymnotin}\ \isavar{gp}\ {\isasymLongrightarrow}\ {\isasymnot}\ \isaconst{gtg{\isacharunderscore}{\kern0pt}ent}\ \isavar{gp}\ {\isacharparenleft}{\kern0pt}\isaconst{TwN}\ {\isadigit{0}}{\isacharparenright}{\kern0pt}\ {\isacharbraceleft}{\kern0pt}{\isacharbar}{\kern0pt}{\isacharbar}{\kern0pt}{\isacharbraceright}{\kern0pt}\ {\isacharparenleft}{\kern0pt}\isactrlbold {\isadigit{0}}\ \isactrlbold {\isacharequal}{\kern0pt}\ \isactrlbold {\isadigit{1}}{\isacharparenright}{\kern0pt}}%
}%
\SNIP{Hybrids-Paper-Statements:thm:gtg-rz+1-0}{%
\isakeywordONE{thm}\isamarkupfalse%
\ gtg{\isacharunderscore}{\kern0pt}rz{\isachardot}{\kern0pt}simps%
\isanewline%
}%
\SNIP{Hybrids-Paper-Statements:thm:gtg-rz+1-1}{%
\isa{\isaconst{gtg{\isacharunderscore}{\kern0pt}rz}\ \isavar{k}\ {\isacharparenleft}{\kern0pt}\isaconst{trmVar}\ \isavar{v}{\isacharparenright}{\kern0pt}\ {\isacharequal}{\kern0pt}\ \isaconst{trmVar}\ \isavar{v}\isasep\isanewline%
}%
\SNIP{Hybrids-Paper-Statements:thm:gtg-rz+1-2}{%
\isaconst{gtg{\isacharunderscore}{\kern0pt}rz}\ \isavar{k}\ {\isacharparenleft}{\kern0pt}\isaconst{trmOpr}\ \isavar{c}\ \isavar{nb}\ \isavar{ts}{\isacharparenright}{\kern0pt}\ {\isacharequal}{\kern0pt}\ {\isacharparenleft}{\kern0pt}case\ \isavar{ts}\ of\ {\isacharbrackleft}{\kern0pt}{\isacharbrackright}{\kern0pt}\ {\isasymRightarrow}\ \isaconst{trmOpr}\ \isavar{c}\ \isavar{nb}\ \isavar{ts}\ {\isacharbar}{\kern0pt}\ {\isacharbrackleft}{\kern0pt}\isabound{x}{\isacharbrackright}{\kern0pt}\ {\isasymRightarrow}\ if\ \isavar{c}\ {\isacharequal}{\kern0pt}\ {\isadigit{1}}{\isadigit{1}}\ {\isasymand}\ \isavar{nb}\ {\isacharequal}{\kern0pt}\ {\isadigit{1}}\ then\ \isaconst{trm{\isacharunderscore}{\kern0pt}all{\isacharunderscore}{\kern0pt}prim{\isachardot}{\kern0pt}trmAll}\ {\isadigit{1}}{\isadigit{1}}\ {\isacharparenleft}{\kern0pt}\isactrlbold {\isasymnot}\isaconst{trm{\isacharunderscore}{\kern0pt}rel{\isadigit{2}}{\isacharunderscore}{\kern0pt}prim{\isachardot}{\kern0pt}trmRel}\ {\isadigit{1}}{\isadigit{0}}\ \isactrlbold v\isactrlsub {\isadigit{0}}\ {\isacharparenleft}{\kern0pt}\isaconst{trmVar}\ {\isacharparenleft}{\kern0pt}\isaconst{Suc}\ \isavar{k}{\isacharparenright}{\kern0pt}{\isacharparenright}{\kern0pt}\ \isactrlbold {\isasymor}\ \isaconst{gtg{\isacharunderscore}{\kern0pt}rz}\ {\isacharparenleft}{\kern0pt}\isaconst{Suc}\ \isavar{k}{\isacharparenright}{\kern0pt}\ \isabound{x}{\isacharparenright}{\kern0pt}\ else\ \isaconst{trmOpr}\ \isavar{c}\ \isavar{nb}\ {\isacharbrackleft}{\kern0pt}\isaconst{gtg{\isacharunderscore}{\kern0pt}rz}\ \isavar{k}\ \isabound{x}{\isacharbrackright}{\kern0pt}\ {\isacharbar}{\kern0pt}\ {\isacharbrackleft}{\kern0pt}\isabound{x}{\isacharcomma}{\kern0pt}\ \isabound{y}{\isacharbrackright}{\kern0pt}\ {\isasymRightarrow}\ \isaconst{trmOpr}\ \isavar{c}\ \isavar{nb}\ {\isacharbrackleft}{\kern0pt}\isaconst{gtg{\isacharunderscore}{\kern0pt}rz}\ \isavar{k}\ \isabound{x}{\isacharcomma}{\kern0pt}\ \isaconst{gtg{\isacharunderscore}{\kern0pt}rz}\ \isavar{k}\ \isabound{y}{\isacharbrackright}{\kern0pt}\ {\isacharbar}{\kern0pt}\ \isabound{x}\ {\isacharhash}{\kern0pt}\ \isabound{y}\ {\isacharhash}{\kern0pt}\ \isabound{ac}\ {\isacharhash}{\kern0pt}\ \isabound{list}\ {\isasymRightarrow}\ \isaconst{trmOpr}\ \isavar{c}\ \isavar{nb}\ \isavar{ts}{\isacharparenright}{\kern0pt}}%
}%
\SNIP{Hybrids-Paper-Statements:thm:gtg-zfax+1-0}{%
\isakeywordONE{thm}\isamarkupfalse%
\ gtg{\isacharunderscore}{\kern0pt}zfax{\isachardot}{\kern0pt}intros%
\isanewline%
}%
\SNIP{Hybrids-Paper-Statements:thm:gtg-zfax+1-1}{%
\isa{\isaconst{gtg{\isacharunderscore}{\kern0pt}zfax}\ {\isacharparenleft}{\kern0pt}\isaconst{zf{\isacharunderscore}{\kern0pt}syntax{\isachardot}{\kern0pt}zf{\isacharunderscore}{\kern0pt}ext}\ {\isasymlbrace}\isaconst{roNot}{\isasymrbrace}\ {\isasymlbrace}\isaconst{roOr}{\isasymrbrace}\ {\isasymlbrace}\isaconst{roEq}{\isasymrbrace}\ {\isadigit{1}}{\isadigit{0}}\ {\isadigit{1}}{\isadigit{1}}{\isacharparenright}{\kern0pt}\isasep\isanewline%
}%
\SNIP{Hybrids-Paper-Statements:thm:gtg-zfax+1-2}{%
\isaconst{gtg{\isacharunderscore}{\kern0pt}zfax}\ {\isacharparenleft}{\kern0pt}\isaconst{zf{\isacharunderscore}{\kern0pt}syntax{\isachardot}{\kern0pt}zf{\isacharunderscore}{\kern0pt}pair}\ {\isasymlbrace}\isaconst{roNot}{\isasymrbrace}\ {\isasymlbrace}\isaconst{roOr}{\isasymrbrace}\ {\isasymlbrace}\isaconst{roEq}{\isasymrbrace}\ {\isadigit{1}}{\isadigit{0}}\ {\isadigit{1}}{\isadigit{1}}{\isacharparenright}{\kern0pt}\isasep\isanewline%
}%
\SNIP{Hybrids-Paper-Statements:thm:gtg-zfax+1-3}{%
\isaconst{gtg{\isacharunderscore}{\kern0pt}zfax}\ {\isacharparenleft}{\kern0pt}\isaconst{zf{\isacharunderscore}{\kern0pt}syntax{\isachardot}{\kern0pt}zf{\isacharunderscore}{\kern0pt}union}\ {\isasymlbrace}\isaconst{roNot}{\isasymrbrace}\ {\isasymlbrace}\isaconst{roOr}{\isasymrbrace}\ {\isadigit{1}}{\isadigit{0}}\ {\isadigit{1}}{\isadigit{1}}{\isacharparenright}{\kern0pt}\isasep\isanewline%
}%
\SNIP{Hybrids-Paper-Statements:thm:gtg-zfax+1-4}{%
\isaconst{gtg{\isacharunderscore}{\kern0pt}zfax}\ {\isacharparenleft}{\kern0pt}\isaconst{zf{\isacharunderscore}{\kern0pt}syntax{\isachardot}{\kern0pt}zf{\isacharunderscore}{\kern0pt}pow}\ {\isasymlbrace}\isaconst{roNot}{\isasymrbrace}\ {\isasymlbrace}\isaconst{roOr}{\isasymrbrace}\ {\isadigit{1}}{\isadigit{0}}\ {\isadigit{1}}{\isadigit{1}}{\isacharparenright}{\kern0pt}\isasep\isanewline%
}%
\SNIP{Hybrids-Paper-Statements:thm:gtg-zfax+1-5}{%
\isaconst{gtg{\isacharunderscore}{\kern0pt}zfax}\ {\isacharparenleft}{\kern0pt}\isaconst{zf{\isacharunderscore}{\kern0pt}syntax{\isachardot}{\kern0pt}zf{\isacharunderscore}{\kern0pt}inf}\ {\isasymlbrace}\isaconst{roNot}{\isasymrbrace}\ {\isasymlbrace}\isaconst{roOr}{\isasymrbrace}\ {\isasymlbrace}\isaconst{roEq}{\isasymrbrace}\ {\isadigit{1}}{\isadigit{0}}\ {\isadigit{1}}{\isadigit{1}}{\isacharparenright}{\kern0pt}\isasep\isanewline%
}%
\SNIP{Hybrids-Paper-Statements:thm:gtg-zfax+1-6}{%
\isaconst{gtg{\isacharunderscore}{\kern0pt}zfax}\ {\isacharparenleft}{\kern0pt}\isaconst{zf{\isacharunderscore}{\kern0pt}syntax{\isachardot}{\kern0pt}zf{\isacharunderscore}{\kern0pt}found}\ {\isasymlbrace}\isaconst{roNot}{\isasymrbrace}\ {\isasymlbrace}\isaconst{roOr}{\isasymrbrace}\ {\isadigit{1}}{\isadigit{0}}\ {\isadigit{1}}{\isadigit{1}}{\isacharparenright}{\kern0pt}\isasep\isanewline%
}%
\SNIP{Hybrids-Paper-Statements:thm:gtg-zfax+1-7}{%
{\isasymlbrakk}\isaconst{zf{\isacharunderscore}{\kern0pt}syntax{\isachardot}{\kern0pt}zz{\isacharunderscore}{\kern0pt}zwf}\ {\isasymlbrace}\isaconst{roNot}{\isasymrbrace}\ {\isasymlbrace}\isaconst{roOr}{\isasymrbrace}\ {\isasymlbrace}\isaconst{roEq}{\isasymrbrace}\ {\isadigit{1}}{\isadigit{0}}\ {\isadigit{1}}{\isadigit{1}}\ \isavar{{\isasymphi}}{\isacharsemicolon}{\kern0pt}\ \isaconst{fresh}\ {\isacharparenleft}{\kern0pt}\isaconst{Suc}\ \isavar{m}{\isacharparenright}{\kern0pt}\ \isavar{{\isasymphi}}{\isasymrbrakk}\ {\isasymLongrightarrow}\ \isaconst{gtg{\isacharunderscore}{\kern0pt}zfax}\ {\isacharparenleft}{\kern0pt}\isaconst{gtg{\isacharunderscore}{\kern0pt}zcl}\ \isavar{m}\ {\isacharparenleft}{\kern0pt}\isaconst{zf{\isacharunderscore}{\kern0pt}syntax{\isachardot}{\kern0pt}zf{\isacharunderscore}{\kern0pt}sep}\ {\isasymlbrace}\isaconst{roNot}{\isasymrbrace}\ {\isasymlbrace}\isaconst{roOr}{\isasymrbrace}\ {\isadigit{1}}{\isadigit{0}}\ {\isadigit{1}}{\isadigit{1}}\ \isavar{{\isasymphi}}{\isacharparenright}{\kern0pt}{\isacharparenright}{\kern0pt}\isasep\isanewline%
}%
\SNIP{Hybrids-Paper-Statements:thm:gtg-zfax+1-8}{%
{\isasymlbrakk}\isaconst{zf{\isacharunderscore}{\kern0pt}syntax{\isachardot}{\kern0pt}zz{\isacharunderscore}{\kern0pt}zwf}\ {\isasymlbrace}\isaconst{roNot}{\isasymrbrace}\ {\isasymlbrace}\isaconst{roOr}{\isasymrbrace}\ {\isasymlbrace}\isaconst{roEq}{\isasymrbrace}\ {\isadigit{1}}{\isadigit{0}}\ {\isadigit{1}}{\isadigit{1}}\ \isavar{{\isasymphi}}{\isacharsemicolon}{\kern0pt}\ \isaconst{fresh}\ {\isacharparenleft}{\kern0pt}\isaconst{Suc}\ {\isacharparenleft}{\kern0pt}\isaconst{Suc}\ \isavar{m}{\isacharparenright}{\kern0pt}{\isacharparenright}{\kern0pt}\ \isavar{{\isasymphi}}{\isasymrbrakk}\ {\isasymLongrightarrow}\ \isaconst{gtg{\isacharunderscore}{\kern0pt}zfax}\ {\isacharparenleft}{\kern0pt}\isaconst{gtg{\isacharunderscore}{\kern0pt}zcl}\ \isavar{m}\ {\isacharparenleft}{\kern0pt}\isaconst{zf{\isacharunderscore}{\kern0pt}syntax{\isachardot}{\kern0pt}zf{\isacharunderscore}{\kern0pt}rep}\ {\isasymlbrace}\isaconst{roNot}{\isasymrbrace}\ {\isasymlbrace}\isaconst{roOr}{\isasymrbrace}\ {\isasymlbrace}\isaconst{roEq}{\isasymrbrace}\ {\isadigit{1}}{\isadigit{0}}\ {\isadigit{1}}{\isadigit{1}}\ \isavar{{\isasymphi}}{\isacharparenright}{\kern0pt}{\isacharparenright}{\kern0pt}}%
}%
\SNIP{Hybrids-Paper-Statements:thm:gtg-zfcax-def+1-0}{%
\isakeywordONE{thm}\isamarkupfalse%
\ gtg{\isacharunderscore}{\kern0pt}zfcax{\isacharunderscore}{\kern0pt}def%
\isanewline%
}%
\SNIP{Hybrids-Paper-Statements:thm:gtg-zfcax-def+1-1}{%
\isa{\isaconst{gtg{\isacharunderscore}{\kern0pt}zfcax}\ \isavar{ax}\ {\isasymequiv}\ \isaconst{gtg{\isacharunderscore}{\kern0pt}zfax}\ \isavar{ax}\ {\isasymor}\ \isavar{ax}\ {\isacharequal}{\kern0pt}\ \isaconst{zf{\isacharunderscore}{\kern0pt}syntax{\isachardot}{\kern0pt}zf{\isacharunderscore}{\kern0pt}ac}\ {\isasymlbrace}\isaconst{roNot}{\isasymrbrace}\ {\isasymlbrace}\isaconst{roOr}{\isasymrbrace}\ {\isasymlbrace}\isaconst{roEq}{\isasymrbrace}\ {\isadigit{1}}{\isadigit{0}}\ {\isadigit{1}}{\isadigit{1}}}%
}%
\SNIP{Hybrids-Paper-Statements:thm:gtg-cRM-def+1-0}{%
\isakeywordONE{thm}\isamarkupfalse%
\ gtg{\isacharunderscore}{\kern0pt}cRM{\isacharunderscore}{\kern0pt}def%
\isanewline%
}%
\SNIP{Hybrids-Paper-Statements:thm:gtg-cRM-def+1-1}{%
\isa{\isaconst{gtg{\isacharunderscore}{\kern0pt}cRM}\ \isavar{k}\ \isavar{ax}\ {\isasymequiv}\ \isactrlbold {\isasymnot}\isaconst{trm{\isacharunderscore}{\kern0pt}all{\isacharunderscore}{\kern0pt}prim{\isachardot}{\kern0pt}trmAll}\ {\isadigit{1}}{\isadigit{1}}\ {\isacharparenleft}{\kern0pt}\isactrlbold {\isasymnot}{\isacharparenleft}{\kern0pt}\isaconst{gtg{\isacharunderscore}{\kern0pt}cUniv{\isadigit{0}}}\ \isactrlbold {\isasymand}\ \isaconst{gtg{\isacharunderscore}{\kern0pt}rz}\ {\isadigit{0}}\ {\isacharparenleft}{\kern0pt}\isaconst{gtg{\isacharunderscore}{\kern0pt}cT}\ \isavar{k}{\isacharparenright}{\kern0pt}\ \isactrlbold {\isasymand}\ \isaconst{gtg{\isacharunderscore}{\kern0pt}rz}\ {\isadigit{0}}\ \isavar{ax}{\isacharparenright}{\kern0pt}{\isacharparenright}{\kern0pt}}%
}%
\SNIP{Hybrids-Paper-Statements:thm:gtg-ent-top-models-c+1-0}{%
\isakeywordONE{thm}\isamarkupfalse%
\ gtg{\isacharunderscore}{\kern0pt}ent{\isacharunderscore}{\kern0pt}top{\isacharunderscore}{\kern0pt}models{\isacharunderscore}{\kern0pt}c%
\isanewline%
}%
\SNIP{Hybrids-Paper-Statements:thm:gtg-ent-top-models-c+1-1}{%
\isa{\isaconst{gtg{\isacharunderscore}{\kern0pt}zfcax}\ \isavar{ax}\ {\isasymLongrightarrow}\ \isaconst{gtg{\isacharunderscore}{\kern0pt}ent}\ \isavar{gp}\ {\isacharparenleft}{\kern0pt}\isaconst{TwN}\ {\isacharparenleft}{\kern0pt}\isaconst{Suc}\ {\isacharparenleft}{\kern0pt}\isaconst{Suc}\ \isavar{k}{\isacharparenright}{\kern0pt}{\isacharparenright}{\kern0pt}{\isacharparenright}{\kern0pt}\ \isavar{{\isasymGamma}}\ {\isacharparenleft}{\kern0pt}\isaconst{gset{\isacharunderscore}{\kern0pt}ops{\isachardot}{\kern0pt}gz{\isacharunderscore}{\kern0pt}tr}\ \isaconst{gzEq}\ \isaconst{gzMem}\ \isaconst{gzAll}\ {\isacharparenleft}{\kern0pt}\isaconst{gtg{\isacharunderscore}{\kern0pt}cRM}\ \isavar{k}\ \isavar{ax}{\isacharparenright}{\kern0pt}{\isacharparenright}{\kern0pt}}%
}%
\SNIP{Hybrids-Paper-Statements:thm:gtg-ent-univ-models-c+1-0}{%
\isakeywordONE{thm}\isamarkupfalse%
\ gtg{\isacharunderscore}{\kern0pt}ent{\isacharunderscore}{\kern0pt}univ{\isacharunderscore}{\kern0pt}models{\isacharunderscore}{\kern0pt}c%
\isanewline%
}%
\SNIP{Hybrids-Paper-Statements:thm:gtg-ent-univ-models-c+1-1}{%
\isa{\isaconst{gtg{\isacharunderscore}{\kern0pt}zfcax}\ \isavar{ax}\ {\isasymLongrightarrow}\ \isaconst{gtg{\isacharunderscore}{\kern0pt}ent}\ \isavar{gp}\ {\isacharparenleft}{\kern0pt}\isaconst{TwN}\ {\isacharparenleft}{\kern0pt}\isaconst{Suc}\ {\isadigit{0}}{\isacharparenright}{\kern0pt}{\isacharparenright}{\kern0pt}\ \isavar{{\isasymGamma}}\ {\isacharparenleft}{\kern0pt}\isaconst{gset{\isacharunderscore}{\kern0pt}ops{\isachardot}{\kern0pt}gz{\isacharunderscore}{\kern0pt}tr}\ \isaconst{gzEq}\ \isaconst{gzMem}\ \isaconst{gzAll}\ {\isacharparenleft}{\kern0pt}\isaconst{gtg{\isacharunderscore}{\kern0pt}cRM{\isadigit{1}}}\ \isavar{ax}{\isacharparenright}{\kern0pt}{\isacharparenright}{\kern0pt}}%
}%
\SNIP{Hybrids-Paper-Statements:thm:gtg-ConZFC-T+1-0}{%
\isakeywordONE{thm}\isamarkupfalse%
\ gtg{\isacharunderscore}{\kern0pt}ConZFC{\isacharunderscore}{\kern0pt}T%
\isanewline%
}%
\SNIP{Hybrids-Paper-Statements:thm:gtg-ConZFC-T+1-1}{%
\isa{{\isasymlbrakk}\isaconst{PNind}\ {\isasymin}\ \isavar{gp}{\isacharsemicolon}{\kern0pt}\ \isaconst{PSati}\ {\isasymin}\ \isavar{gp}{\isasymrbrakk}\ {\isasymLongrightarrow}\ \isaconst{gtg{\isacharunderscore}{\kern0pt}ent}\ \isavar{gp}\ {\isacharparenleft}{\kern0pt}\isaconst{TwN}\ {\isacharparenleft}{\kern0pt}\isaconst{Suc}\ \isavar{k}{\isacharparenright}{\kern0pt}{\isacharparenright}{\kern0pt}\ {\isasymemptyset}\ {\isacharparenleft}{\kern0pt}\isaconst{rga{\isachardot}{\kern0pt}ConOf}\ {\isacharparenleft}{\kern0pt}\isaconst{rga{\isachardot}{\kern0pt}iChkD}\ {\isacharparenleft}{\kern0pt}\isaconst{rga{\isachardot}{\kern0pt}drvChkIdxG}\ {\isacharparenleft}{\kern0pt}\isaconst{rga{\isachardot}{\kern0pt}gtgc{\isacharunderscore}{\kern0pt}tbl}\ {\isacharbrackleft}{\kern0pt}\isaconst{gtg{\isacharunderscore}{\kern0pt}cT}\ \isavar{k}{\isacharbrackright}{\kern0pt}{\isacharparenright}{\kern0pt}{\isacharparenright}{\kern0pt}{\isacharparenright}{\kern0pt}\ \isaconst{rga{\isachardot}{\kern0pt}cz{\isacharunderscore}{\kern0pt}badE}{\isacharparenright}{\kern0pt}}%
}%
\SNIP{Hybrids-Paper-Statements:thm:gtg-ConZFC-T-le+1-0}{%
\isakeywordONE{thm}\isamarkupfalse%
\ gtg{\isacharunderscore}{\kern0pt}ConZFC{\isacharunderscore}{\kern0pt}T{\isacharunderscore}{\kern0pt}le%
\isanewline%
}%
\SNIP{Hybrids-Paper-Statements:thm:gtg-ConZFC-T-le+1-1}{%
\isa{{\isasymlbrakk}\isaconst{PNind}\ {\isasymin}\ \isavar{gp}{\isacharsemicolon}{\kern0pt}\ \isaconst{PSati}\ {\isasymin}\ \isavar{gp}{\isacharsemicolon}{\kern0pt}\ \isaconst{gtg{\isacharunderscore}{\kern0pt}le}\ {\isacharparenleft}{\kern0pt}\isaconst{TwN}\ {\isacharparenleft}{\kern0pt}\isaconst{Suc}\ \isavar{k}{\isacharparenright}{\kern0pt}{\isacharparenright}{\kern0pt}\ \isavar{lv}{\isasymrbrakk}\ {\isasymLongrightarrow}\ \isaconst{gtg{\isacharunderscore}{\kern0pt}ent}\ \isavar{gp}\ \isavar{lv}\ {\isasymemptyset}\ {\isacharparenleft}{\kern0pt}\isaconst{rga{\isachardot}{\kern0pt}ConOf}\ {\isacharparenleft}{\kern0pt}\isaconst{rga{\isachardot}{\kern0pt}iChkD}\ {\isacharparenleft}{\kern0pt}\isaconst{rga{\isachardot}{\kern0pt}drvChkIdxG}\ {\isacharparenleft}{\kern0pt}\isaconst{rga{\isachardot}{\kern0pt}gtgc{\isacharunderscore}{\kern0pt}tbl}\ {\isacharbrackleft}{\kern0pt}\isaconst{gtg{\isacharunderscore}{\kern0pt}cT}\ \isavar{k}{\isacharbrackright}{\kern0pt}{\isacharparenright}{\kern0pt}{\isacharparenright}{\kern0pt}{\isacharparenright}{\kern0pt}\ \isaconst{rga{\isachardot}{\kern0pt}cz{\isacharunderscore}{\kern0pt}badE}{\isacharparenright}{\kern0pt}}%
}%
\SNIP{Hybrids-Paper-Statements:thm:gtg-ConZFC-A+1-0}{%
\isakeywordONE{thm}\isamarkupfalse%
\ gtg{\isacharunderscore}{\kern0pt}ConZFC{\isacharunderscore}{\kern0pt}A%
\isanewline%
}%
\SNIP{Hybrids-Paper-Statements:thm:gtg-ConZFC-A+1-1}{%
\isa{{\isasymlbrakk}\isaconst{PNind}\ {\isasymin}\ \isavar{gp}{\isacharsemicolon}{\kern0pt}\ \isaconst{PSati}\ {\isasymin}\ \isavar{gp}{\isasymrbrakk}\ {\isasymLongrightarrow}\ \isaconst{gtg{\isacharunderscore}{\kern0pt}ent}\ \isavar{gp}\ \isaconst{TwA}\ {\isasymemptyset}\ {\isacharparenleft}{\kern0pt}\isaconst{rga{\isachardot}{\kern0pt}ConOf}\ {\isacharparenleft}{\kern0pt}\isaconst{rga{\isachardot}{\kern0pt}iChkD}\ {\isacharparenleft}{\kern0pt}\isaconst{rga{\isachardot}{\kern0pt}drvChkIdxG}\ {\isacharparenleft}{\kern0pt}\isaconst{rga{\isachardot}{\kern0pt}gtgc{\isacharunderscore}{\kern0pt}tbl}\ {\isacharbrackleft}{\kern0pt}\isaconst{gtg{\isacharunderscore}{\kern0pt}cAxA}{\isacharbrackright}{\kern0pt}{\isacharparenright}{\kern0pt}{\isacharparenright}{\kern0pt}{\isacharparenright}{\kern0pt}\ \isaconst{rga{\isachardot}{\kern0pt}cz{\isacharunderscore}{\kern0pt}badE}{\isacharparenright}{\kern0pt}}%
}%
\SNIP{Hybrids-Paper-Statements:thm:gtg-ConZFC-T-nonvac+1-0}{%
\isakeywordONE{thm}\isamarkupfalse%
\ gtg{\isacharunderscore}{\kern0pt}ConZFC{\isacharunderscore}{\kern0pt}T{\isacharunderscore}{\kern0pt}nonvac%
\isanewline%
}%
\SNIP{Hybrids-Paper-Statements:thm:gtg-ConZFC-T-nonvac+1-1}{%
\isa{{\isasymlbrakk}\isaconst{PNind}\ {\isasymin}\ \isavar{gp}{\isacharsemicolon}{\kern0pt}\ \isaconst{PSati}\ {\isasymin}\ \isavar{gp}{\isacharsemicolon}{\kern0pt}\ \isaconst{prf{\isacharunderscore}{\kern0pt}derives{\isachardot}{\kern0pt}valid}\ {\isacharparenleft}{\kern0pt}\isaconst{rga{\isachardot}{\kern0pt}cz{\isacharunderscore}{\kern0pt}DR}\ {\isacharparenleft}{\kern0pt}\isaconst{rga{\isachardot}{\kern0pt}gtgc{\isacharunderscore}{\kern0pt}rel}\ {\isacharbrackleft}{\kern0pt}\isaconst{gtg{\isacharunderscore}{\kern0pt}cT}\ \isavar{k}{\isacharbrackright}{\kern0pt}{\isacharparenright}{\kern0pt}{\isacharparenright}{\kern0pt}\ \isavar{Q}{\isacharsemicolon}{\kern0pt}\ \isavar{Q}\ {\isasymC}{\isasymlbrakk}{\isacharbraceleft}{\kern0pt}{\isacharbar}{\kern0pt}{\isacharbar}{\kern0pt}{\isacharbraceright}{\kern0pt}\ {\isasymturnstile}\ \isactrlbold {\isasymnot}\isactrlbold v\isactrlsub {\isadigit{0}}\ \isactrlbold {\isacharequal}{\kern0pt}\ \isactrlbold v\isactrlsub {\isadigit{0}}{\isasymrbrakk}{\isasymrbrakk}\ {\isasymLongrightarrow}\ \isaconst{gtg{\isacharunderscore}{\kern0pt}ent}\ \isavar{gp}\ {\isacharparenleft}{\kern0pt}\isaconst{TwN}\ {\isacharparenleft}{\kern0pt}\isaconst{Suc}\ \isavar{k}{\isacharparenright}{\kern0pt}{\isacharparenright}{\kern0pt}\ {\isacharbraceleft}{\kern0pt}{\isacharbar}{\kern0pt}{\isacharbar}{\kern0pt}{\isacharbraceright}{\kern0pt}\ {\isacharparenleft}{\kern0pt}\isactrlbold {\isadigit{0}}\ \isactrlbold {\isacharequal}{\kern0pt}\ \isactrlbold {\isadigit{1}}{\isacharparenright}{\kern0pt}}%
}%
\SNIP{Hybrids-Paper-Statements:thm:gtg-ConZFC-A-nonvac+1-0}{%
\isakeywordONE{thm}\isamarkupfalse%
\ gtg{\isacharunderscore}{\kern0pt}ConZFC{\isacharunderscore}{\kern0pt}A{\isacharunderscore}{\kern0pt}nonvac%
\isanewline%
}%
\SNIP{Hybrids-Paper-Statements:thm:gtg-ConZFC-A-nonvac+1-1}{%
\isa{{\isasymlbrakk}\isaconst{PNind}\ {\isasymin}\ \isavar{gp}{\isacharsemicolon}{\kern0pt}\ \isaconst{PSati}\ {\isasymin}\ \isavar{gp}{\isacharsemicolon}{\kern0pt}\ \isaconst{prf{\isacharunderscore}{\kern0pt}derives{\isachardot}{\kern0pt}valid}\ {\isacharparenleft}{\kern0pt}\isaconst{rga{\isachardot}{\kern0pt}cz{\isacharunderscore}{\kern0pt}DR}\ {\isacharparenleft}{\kern0pt}\isaconst{rga{\isachardot}{\kern0pt}gtgc{\isacharunderscore}{\kern0pt}rel}\ {\isacharbrackleft}{\kern0pt}\isaconst{gtg{\isacharunderscore}{\kern0pt}cAxA}{\isacharbrackright}{\kern0pt}{\isacharparenright}{\kern0pt}{\isacharparenright}{\kern0pt}\ \isavar{Q}{\isacharsemicolon}{\kern0pt}\ \isavar{Q}\ {\isasymC}{\isasymlbrakk}{\isacharbraceleft}{\kern0pt}{\isacharbar}{\kern0pt}{\isacharbar}{\kern0pt}{\isacharbraceright}{\kern0pt}\ {\isasymturnstile}\ \isactrlbold {\isasymnot}\isactrlbold v\isactrlsub {\isadigit{0}}\ \isactrlbold {\isacharequal}{\kern0pt}\ \isactrlbold v\isactrlsub {\isadigit{0}}{\isasymrbrakk}{\isasymrbrakk}\ {\isasymLongrightarrow}\ \isaconst{gtg{\isacharunderscore}{\kern0pt}ent}\ \isavar{gp}\ \isaconst{TwA}\ {\isacharbraceleft}{\kern0pt}{\isacharbar}{\kern0pt}{\isacharbar}{\kern0pt}{\isacharbraceright}{\kern0pt}\ {\isacharparenleft}{\kern0pt}\isactrlbold {\isadigit{0}}\ \isactrlbold {\isacharequal}{\kern0pt}\ \isactrlbold {\isadigit{1}}{\isacharparenright}{\kern0pt}}%
}%
\SNIP{Hybrids-Paper-Statements:thm:gmt-gtg-reduce+1-0}{%
\isakeywordONE{thm}\isamarkupfalse%
\ gmt{\isacharunderscore}{\kern0pt}gtg{\isacharunderscore}{\kern0pt}reduce%
\isanewline%
}%
\SNIP{Hybrids-Paper-Statements:thm:gmt-gtg-reduce+1-1}{%
\isa{\isaconst{gmt{\isacharunderscore}{\kern0pt}der}\ {\isacharparenleft}{\kern0pt}\isaconst{enat}\ \isavar{n}{\isacharparenright}{\kern0pt}\ {\isacharparenleft}{\kern0pt}\isaconst{gmtJEl}\ {\isacharbrackleft}{\kern0pt}{\isacharbrackright}{\kern0pt}\ \isavar{c}\ {\isacharparenleft}{\kern0pt}\isaconst{gmtFin}\ {\isadigit{0}}{\isacharparenright}{\kern0pt}{\isacharparenright}{\kern0pt}\ {\isasymLongrightarrow}\ \isaconst{gtg{\isacharunderscore}{\kern0pt}ent}\ {\isacharbraceleft}{\kern0pt}\isaconst{PInf}{\isacharbraceright}{\kern0pt}\ {\isacharparenleft}{\kern0pt}\isaconst{TwN}\ \isavar{n}{\isacharparenright}{\kern0pt}\ {\isacharbraceleft}{\kern0pt}{\isacharbar}{\kern0pt}{\isacharbar}{\kern0pt}{\isacharbraceright}{\kern0pt}\ {\isacharparenleft}{\kern0pt}\isactrlbold {\isadigit{0}}\ \isactrlbold {\isacharequal}{\kern0pt}\ \isactrlbold {\isadigit{1}}{\isacharparenright}{\kern0pt}\isasep\isanewline%
}%
\SNIP{Hybrids-Paper-Statements:thm:gmt-gtg-reduce+1-2}{%
\isaconst{gmt{\isacharunderscore}{\kern0pt}der}\ {\isacharparenleft}{\kern0pt}\isaconst{enat}\ \isavar{n}{\isacharparenright}{\kern0pt}\ {\isacharparenleft}{\kern0pt}\isaconst{gmtJElEq}\ {\isacharbrackleft}{\kern0pt}{\isacharbrackright}{\kern0pt}\ \isaconst{gmtZero}\ {\isacharparenleft}{\kern0pt}\isaconst{gmtSuc}\ \isaconst{gmtZero}{\isacharparenright}{\kern0pt}\ \isaconst{gmtNat}{\isacharparenright}{\kern0pt}\ {\isasymLongrightarrow}\ \isaconst{gtg{\isacharunderscore}{\kern0pt}ent}\ {\isacharbraceleft}{\kern0pt}\isaconst{PInf}{\isacharbraceright}{\kern0pt}\ {\isacharparenleft}{\kern0pt}\isaconst{TwN}\ \isavar{n}{\isacharparenright}{\kern0pt}\ {\isacharbraceleft}{\kern0pt}{\isacharbar}{\kern0pt}{\isacharbar}{\kern0pt}{\isacharbraceright}{\kern0pt}\ {\isacharparenleft}{\kern0pt}\isactrlbold {\isadigit{0}}\ \isactrlbold {\isacharequal}{\kern0pt}\ \isactrlbold {\isadigit{1}}{\isacharparenright}{\kern0pt}}%
}%
\SNIP{Hybrids-Paper-Statements:thm:gmt-gtg-reduce-fin+1-0}{%
\isakeywordONE{thm}\isamarkupfalse%
\ gmt{\isacharunderscore}{\kern0pt}gtg{\isacharunderscore}{\kern0pt}reduce{\isacharunderscore}{\kern0pt}fin%
\isanewline%
}%
\SNIP{Hybrids-Paper-Statements:thm:gmt-gtg-reduce-fin+1-1}{%
\isa{\isaconst{gmt{\isacharunderscore}{\kern0pt}der{\isacharunderscore}{\kern0pt}fin}\ {\isacharparenleft}{\kern0pt}\isaconst{enat}\ \isavar{n}{\isacharparenright}{\kern0pt}\ {\isacharparenleft}{\kern0pt}\isaconst{gmtJEl}\ {\isacharbrackleft}{\kern0pt}{\isacharbrackright}{\kern0pt}\ \isavar{c}\ {\isacharparenleft}{\kern0pt}\isaconst{gmtFin}\ {\isadigit{0}}{\isacharparenright}{\kern0pt}{\isacharparenright}{\kern0pt}\ {\isasymLongrightarrow}\ \isaconst{gtg{\isacharunderscore}{\kern0pt}ent}\ {\isacharbraceleft}{\kern0pt}{\isacharbraceright}{\kern0pt}\ {\isacharparenleft}{\kern0pt}\isaconst{TwN}\ \isavar{n}{\isacharparenright}{\kern0pt}\ {\isacharbraceleft}{\kern0pt}{\isacharbar}{\kern0pt}{\isacharbar}{\kern0pt}{\isacharbraceright}{\kern0pt}\ {\isacharparenleft}{\kern0pt}\isactrlbold {\isadigit{0}}\ \isactrlbold {\isacharequal}{\kern0pt}\ \isactrlbold {\isadigit{1}}{\isacharparenright}{\kern0pt}}%
}%
\SNIP{Hybrids-Paper-Statements:thm:gmt-gtg-self+1-0}{%
\isakeywordONE{thm}\isamarkupfalse%
\ gmt{\isacharunderscore}{\kern0pt}gtg{\isacharunderscore}{\kern0pt}self%
\isanewline%
}%
\SNIP{Hybrids-Paper-Statements:thm:gmt-gtg-self+1-1}{%
\isa{\isaconst{gmt{\isacharunderscore}{\kern0pt}der}\ {\isacharparenleft}{\kern0pt}\isaconst{enat}\ \isavar{n}{\isacharparenright}{\kern0pt}\ {\isacharparenleft}{\kern0pt}\isaconst{gmtJEl}\ {\isacharbrackleft}{\kern0pt}{\isacharbrackright}{\kern0pt}\ {\isacharparenleft}{\kern0pt}\isaconst{gmtCU}\ \isavar{l}{\isacharparenright}{\kern0pt}\ {\isacharparenleft}{\kern0pt}\isaconst{gmtU}\ \isavar{l}{\isacharparenright}{\kern0pt}{\isacharparenright}{\kern0pt}\ {\isasymLongrightarrow}\ \isaconst{gtg{\isacharunderscore}{\kern0pt}ent}\ {\isacharbraceleft}{\kern0pt}\isaconst{PInf}{\isacharbraceright}{\kern0pt}\ {\isacharparenleft}{\kern0pt}\isaconst{TwN}\ \isavar{n}{\isacharparenright}{\kern0pt}\ {\isacharbraceleft}{\kern0pt}{\isacharbar}{\kern0pt}{\isacharbar}{\kern0pt}{\isacharbraceright}{\kern0pt}\ {\isacharparenleft}{\kern0pt}\isaconst{gset{\isacharunderscore}{\kern0pt}ops{\isachardot}{\kern0pt}sEx}\ \isaconst{gzAll}\ {\isacharparenleft}{\kern0pt}\isactrlbold {\isasymlambda}\isaconst{gzMem}\ \isactrlbold v\isactrlsub {\isadigit{0}}\ \isactrlbold v\isactrlsub {\isadigit{0}}{\isacharparenright}{\kern0pt}{\isacharparenright}{\kern0pt}}%
}%
\SNIP{Hybrids-Paper-Statements:context:rga+2-0}{%
\isakeywordONE{context}\isamarkupfalse%
\ rga%
}%
\SNIP{Hybrids-Paper-Statements:thm:gzf-ent-iff-entails+1-0}{%
\isakeywordONE{thm}\isamarkupfalse%
\ gzf{\isacharunderscore}{\kern0pt}ent{\isacharunderscore}{\kern0pt}iff{\isacharunderscore}{\kern0pt}entails%
\isanewline%
}%
\SNIP{Hybrids-Paper-Statements:thm:gzf-ent-iff-entails+1-1}{%
\isa{\isaconst{gzf{\isacharunderscore}{\kern0pt}ent}\ \isavar{gp}\ \isavar{{\isasymGamma}}\ \isavar{c}\ {\isacharequal}{\kern0pt}\ \isaconst{prf{\isacharunderscore}{\kern0pt}derives{\isachardot}{\kern0pt}entails}\ {\isacharparenleft}{\kern0pt}\isaconst{gzf{\isacharunderscore}{\kern0pt}derives}\ \isavar{gp}{\isacharparenright}{\kern0pt}\ \isavar{{\isasymGamma}}\ \isavar{c}}%
}%
\SNIP{Hybrids-Paper-Statements:thm:gxh-zf-consistency+1-0}{%
\isakeywordONE{thm}\isamarkupfalse%
\ gxh{\isacharunderscore}{\kern0pt}zf{\isacharunderscore}{\kern0pt}consistency%
\isanewline%
}%
\SNIP{Hybrids-Paper-Statements:thm:gxh-zf-consistency+1-1}{%
\isa{{\isasymlbrakk}\isaconst{PSati}\ {\isasymin}\ \isavar{gp}{\isacharsemicolon}{\kern0pt}\ \isaconst{PInf}\ {\isasymin}\ \isavar{gp}{\isacharsemicolon}{\kern0pt}\ {\isasymnexists}\isabound{Q}{\isachardot}{\kern0pt}\ \isaconst{prf{\isacharunderscore}{\kern0pt}derives{\isachardot}{\kern0pt}proves}\ {\isacharparenleft}{\kern0pt}\isaconst{gzf{\isacharunderscore}{\kern0pt}derives}\ \isavar{gp}{\isacharparenright}{\kern0pt}\ \isabound{Q}\ {\isacharbraceleft}{\kern0pt}{\isacharbar}{\kern0pt}{\isacharbar}{\kern0pt}{\isacharbraceright}{\kern0pt}\ {\isacharparenleft}{\kern0pt}\isactrlbold {\isadigit{0}}\ \isactrlbold {\isacharequal}{\kern0pt}\ \isactrlbold {\isadigit{1}}{\isacharparenright}{\kern0pt}{\isasymrbrakk}\ {\isasymLongrightarrow}\ {\isasymnot}\ \isaconst{gxh{\isacharunderscore}{\kern0pt}incons}\ {\isacharparenleft}{\kern0pt}\isaconst{zf{\isacharunderscore}{\kern0pt}syntax{\isachardot}{\kern0pt}zf{\isacharunderscore}{\kern0pt}axiom}\ {\isasymlbrace}\isaconst{roNot}{\isasymrbrace}\ {\isasymlbrace}\isaconst{roOr}{\isasymrbrace}\ {\isasymlbrace}\isaconst{roEq}{\isasymrbrace}\ {\isadigit{1}}{\isadigit{0}}\ {\isadigit{1}}{\isadigit{1}}\ \isavar{wac}{\isacharparenright}{\kern0pt}\ {\isacharbraceleft}{\kern0pt}{\isacharbraceright}{\kern0pt}\ \isavar{ar}}%
}%
\SNIP{Hybrids-Paper-Statements:thm:cz-chkS-complete+1-0}{%
\isakeywordONE{thm}\isamarkupfalse%
\ cz{\isacharunderscore}{\kern0pt}chkS{\isacharunderscore}{\kern0pt}complete%
\isanewline%
}%
\SNIP{Hybrids-Paper-Statements:thm:cz-chkS-complete+1-1}{%
\isa{{\isasymlbrakk}\isaconst{prf{\isacharunderscore}{\kern0pt}derives{\isachardot}{\kern0pt}valid}\ {\isacharparenleft}{\kern0pt}\isaconst{zf{\isacharunderscore}{\kern0pt}syntax{\isachardot}{\kern0pt}derives}\ {\isasymlbrace}\isaconst{roNot}{\isasymrbrace}\ {\isasymlbrace}\isaconst{roOr}{\isasymrbrace}\ {\isasymlbrace}\isaconst{roEq}{\isasymrbrace}\ {\isadigit{1}}{\isadigit{0}}\ {\isadigit{1}}{\isadigit{1}}\ \isavar{wac}{\isacharparenright}{\kern0pt}\ \isavar{P}{\isacharsemicolon}{\kern0pt}\ \isaconst{zf{\isacharunderscore}{\kern0pt}syntax{\isachardot}{\kern0pt}zz{\isacharunderscore}{\kern0pt}zwf{\isacharunderscore}{\kern0pt}prf}\ {\isasymlbrace}\isaconst{roNot}{\isasymrbrace}\ {\isasymlbrace}\isaconst{roOr}{\isasymrbrace}\ {\isasymlbrace}\isaconst{roEq}{\isasymrbrace}\ {\isadigit{1}}{\isadigit{0}}\ {\isadigit{1}}{\isadigit{1}}\ \isavar{P}{\isacharsemicolon}{\kern0pt}\ \isavar{P}\ {\isasymC}{\isasymlbrakk}{\isacharbraceleft}{\kern0pt}{\isacharbar}{\kern0pt}{\isacharbar}{\kern0pt}{\isacharbraceright}{\kern0pt}\ {\isasymturnstile}\ \isavar{c}{\isasymrbrakk}{\isasymrbrakk}\ {\isasymLongrightarrow}\ {\isasymexists}\isabound{L}{\isachardot}{\kern0pt}\ {\isasymemptyset}\ {\isasymturnstile}\ \isaconst{iChkD}\ {\isacharparenleft}{\kern0pt}\isaconst{drvChkIdxG}\ {\isacharparenleft}{\kern0pt}\isaconst{cz{\isacharunderscore}{\kern0pt}tblS}\ \isavar{wac}{\isacharparenright}{\kern0pt}{\isacharparenright}{\kern0pt}\ {\isacharparenleft}{\kern0pt}\isactrlbold n\isabound{L}{\isacharparenright}{\kern0pt}\ {\isacharparenleft}{\kern0pt}\isactrlbold n{\isasymlbrace}\isavar{c}{\isasymrbrace}{\isacharparenright}{\kern0pt}}%
}%
\SNIP{Hybrids-Paper-Statements:thm:cz-tblS-accept-iff+1-0}{%
\isakeywordONE{thm}\isamarkupfalse%
\ cz{\isacharunderscore}{\kern0pt}tblS{\isacharunderscore}{\kern0pt}accept{\isacharunderscore}{\kern0pt}iff%
\isanewline%
}%
\SNIP{Hybrids-Paper-Statements:thm:cz-tblS-accept-iff+1-1}{%
\isa{\isaconst{zf{\isacharunderscore}{\kern0pt}syntax{\isachardot}{\kern0pt}zz{\isacharunderscore}{\kern0pt}zwf}\ {\isasymlbrace}\isaconst{roNot}{\isasymrbrace}\ {\isasymlbrace}\isaconst{roOr}{\isasymrbrace}\ {\isasymlbrace}\isaconst{roEq}{\isasymrbrace}\ {\isadigit{1}}{\isadigit{0}}\ {\isadigit{1}}{\isadigit{1}}\ \isavar{c}\ {\isasymLongrightarrow}\ {\isacharparenleft}{\kern0pt}{\isasymexists}\isabound{L}{\isachardot}{\kern0pt}\ {\isasymemptyset}\ {\isasymturnstile}\ \isaconst{iChkD}\ {\isacharparenleft}{\kern0pt}\isaconst{drvChkIdxG}\ {\isacharparenleft}{\kern0pt}\isaconst{cz{\isacharunderscore}{\kern0pt}tblS}\ \isavar{wac}{\isacharparenright}{\kern0pt}{\isacharparenright}{\kern0pt}\ {\isacharparenleft}{\kern0pt}\isactrlbold n\isabound{L}{\isacharparenright}{\kern0pt}\ {\isacharparenleft}{\kern0pt}\isactrlbold n{\isasymlbrace}\isavar{c}{\isasymrbrace}{\isacharparenright}{\kern0pt}{\isacharparenright}{\kern0pt}\ {\isacharequal}{\kern0pt}\ \isaconst{gzthm}\ \isavar{wac}\ {\isacharbraceleft}{\kern0pt}{\isacharbar}{\kern0pt}{\isacharbar}{\kern0pt}{\isacharbraceright}{\kern0pt}\ \isavar{c}}%
}%
\SNIP{Hybrids-Paper-Statements:thm:cz-tblZFCS-accept-iff+1-0}{%
\isakeywordONE{thm}\isamarkupfalse%
\ cz{\isacharunderscore}{\kern0pt}tblZFCS{\isacharunderscore}{\kern0pt}accept{\isacharunderscore}{\kern0pt}iff%
\isanewline%
}%
\SNIP{Hybrids-Paper-Statements:thm:cz-tblZFCS-accept-iff+1-1}{%
\isa{{\isacharparenleft}{\kern0pt}{\isasymexists}\isabound{L}{\isachardot}{\kern0pt}\ {\isasymemptyset}\ {\isasymturnstile}\ \isaconst{iChkD}\ {\isacharparenleft}{\kern0pt}\isaconst{drvChkIdxG}\ \isaconst{cz{\isacharunderscore}{\kern0pt}tblZFCS}{\isacharparenright}{\kern0pt}\ {\isacharparenleft}{\kern0pt}\isactrlbold n\isabound{L}{\isacharparenright}{\kern0pt}\ \isaconst{cz{\isacharunderscore}{\kern0pt}badE}{\isacharparenright}{\kern0pt}\ {\isacharequal}{\kern0pt}\ \isaconst{gzthm}\ \isaconst{True}\ {\isacharbraceleft}{\kern0pt}{\isacharbar}{\kern0pt}{\isacharbar}{\kern0pt}{\isacharbraceright}{\kern0pt}\ {\isacharparenleft}{\kern0pt}\isactrlbold {\isasymnot}\isactrlbold v\isactrlsub {\isadigit{0}}\ \isactrlbold {\isacharequal}{\kern0pt}\ \isactrlbold v\isactrlsub {\isadigit{0}}{\isacharparenright}{\kern0pt}}%
}%
\SNIP{Hybrids-Paper-Statements:thm:cz-tblZFCS-true-iff+1-0}{%
\isakeywordONE{thm}\isamarkupfalse%
\ cz{\isacharunderscore}{\kern0pt}tblZFCS{\isacharunderscore}{\kern0pt}true{\isacharunderscore}{\kern0pt}iff%
\isanewline%
}%
\SNIP{Hybrids-Paper-Statements:thm:cz-tblZFCS-true-iff+1-1}{%
\isa{\isaconst{omv}\ {\isacharparenleft}{\kern0pt}\isaconst{ConOf}\ {\isacharparenleft}{\kern0pt}\isaconst{iChkD}\ {\isacharparenleft}{\kern0pt}\isaconst{drvChkIdxG}\ \isaconst{cz{\isacharunderscore}{\kern0pt}tblZFCS}{\isacharparenright}{\kern0pt}{\isacharparenright}{\kern0pt}\ \isaconst{cz{\isacharunderscore}{\kern0pt}badE}{\isacharparenright}{\kern0pt}\ {\isasymlbrace}\isaconst{True}{\isasymrbrace}\ {\isacharequal}{\kern0pt}\ {\isacharparenleft}{\kern0pt}{\isasymnot}\ \isaconst{gzthm}\ \isaconst{True}\ {\isacharbraceleft}{\kern0pt}{\isacharbar}{\kern0pt}{\isacharbar}{\kern0pt}{\isacharbraceright}{\kern0pt}\ {\isacharparenleft}{\kern0pt}\isactrlbold {\isasymnot}\isactrlbold v\isactrlsub {\isadigit{0}}\ \isactrlbold {\isacharequal}{\kern0pt}\ \isactrlbold v\isactrlsub {\isadigit{0}}{\isacharparenright}{\kern0pt}{\isacharparenright}{\kern0pt}}%
}%
\SNIP{Hybrids-Paper-Statements:thm:cz-ConOf-true-iffG+1-0}{%
\isakeywordONE{thm}\isamarkupfalse%
\ cz{\isacharunderscore}{\kern0pt}ConOf{\isacharunderscore}{\kern0pt}true{\isacharunderscore}{\kern0pt}iffG%
\isanewline%
}%
\SNIP{Hybrids-Paper-Statements:thm:cz-ConOf-true-iffG+1-1}{%
\isa{{\isasymlbrakk}\isaconst{Syntax{\isacharunderscore}{\kern0pt}Term{\isachardot}{\kern0pt}closed}\ \isavar{bad}{\isacharsemicolon}{\kern0pt}\ {\isasymemptyset}\ {\isasymturnstile}\ \isavar{bad}\ \isactrlbold N{\isasymrbrakk}\ {\isasymLongrightarrow}\ \isaconst{omv}\ {\isacharparenleft}{\kern0pt}\isaconst{ConOf}\ {\isacharparenleft}{\kern0pt}\isaconst{iChkD}\ \isavar{Dt}{\isacharparenright}{\kern0pt}\ \isavar{bad}{\isacharparenright}{\kern0pt}\ {\isasymlbrace}\isaconst{True}{\isasymrbrace}\ {\isacharequal}{\kern0pt}\ {\isacharparenleft}{\kern0pt}{\isasymforall}\isabound{L}{\isachardot}{\kern0pt}\ {\isasymnot}\ {\isasymemptyset}\ {\isasymturnstile}\ \isaconst{iChkD}\ \isavar{Dt}\ {\isacharparenleft}{\kern0pt}\isactrlbold n\isabound{L}{\isacharparenright}{\kern0pt}\ \isavar{bad}{\isacharparenright}{\kern0pt}}%
}%
\SNIP{Hybrids-Paper-Statements:thm:gmk-soundP+1-0}{%
\isakeywordONE{thm}\isamarkupfalse%
\ gmk{\isacharunderscore}{\kern0pt}soundP%
\isanewline%
}%
\SNIP{Hybrids-Paper-Statements:thm:gmk-soundP+1-1}{%
\isa{{\isasymlbrakk}\isaconst{gml{\isacharunderscore}{\kern0pt}derP}\ \isavar{J}{\isacharsemicolon}{\kern0pt}\ \isaconst{gmk{\isacharunderscore}{\kern0pt}vctx}\ {\isacharparenleft}{\kern0pt}\isaconst{gms{\isacharunderscore}{\kern0pt}gml{\isacharunderscore}{\kern0pt}ctx}\ \isavar{J}{\isacharparenright}{\kern0pt}{\isasymrbrakk}\ {\isasymLongrightarrow}\ \isaconst{gmkR{\isachardot}{\kern0pt}gmk{\isacharunderscore}{\kern0pt}holds}\ \isavar{J}}%
}%
\SNIP{Hybrids-Paper-Statements:thm:gmk-closed-El+1-0}{%
\isakeywordONE{thm}\isamarkupfalse%
\ gmk{\isacharunderscore}{\kern0pt}closed{\isacharunderscore}{\kern0pt}El%
\isanewline%
}%
\SNIP{Hybrids-Paper-Statements:thm:gmk-closed-El+1-1}{%
\isa{\isaconst{gml{\isacharunderscore}{\kern0pt}derP}\ {\isacharparenleft}{\kern0pt}\isaconst{JEl}\ {\isacharbrackleft}{\kern0pt}{\isacharbrackright}{\kern0pt}\ \isavar{c}\ \isavar{A}{\isacharparenright}{\kern0pt}\ {\isasymLongrightarrow}\ {\isasymemptyset}\ {\isasymturnstile}\ \isaconst{gmk{\isacharunderscore}{\kern0pt}per}\ {\isacharparenleft}{\kern0pt}\isaconst{gms{\isacharunderscore}{\kern0pt}erT}\ \isavar{A}{\isacharparenright}{\kern0pt}\ \isaconst{gmsV}\ {\isacharbrackleft}{\kern0pt}{\isacharbrackright}{\kern0pt}\ {\isacharparenleft}{\kern0pt}\isaconst{gmkC}\ {\isacharparenleft}{\kern0pt}\isaconst{gms{\isacharunderscore}{\kern0pt}erO}\ \isavar{c}{\isacharparenright}{\kern0pt}\ {\isacharbrackleft}{\kern0pt}{\isacharbrackright}{\kern0pt}{\isacharparenright}{\kern0pt}\ {\isacharparenleft}{\kern0pt}\isaconst{gmkC}\ {\isacharparenleft}{\kern0pt}\isaconst{gms{\isacharunderscore}{\kern0pt}erO}\ \isavar{c}{\isacharparenright}{\kern0pt}\ {\isacharbrackleft}{\kern0pt}{\isacharbrackright}{\kern0pt}{\isacharparenright}{\kern0pt}}%
}%
\SNIP{Hybrids-Paper-Statements:thm:gmk-total-N+1-0}{%
\isakeywordONE{thm}\isamarkupfalse%
\ gmk{\isacharunderscore}{\kern0pt}total{\isacharunderscore}{\kern0pt}N%
\isanewline%
}%
\SNIP{Hybrids-Paper-Statements:thm:gmk-total-N+1-1}{%
\isa{\isaconst{gml{\isacharunderscore}{\kern0pt}derP}\ {\isacharparenleft}{\kern0pt}\isaconst{JEl}\ {\isacharbrackleft}{\kern0pt}{\isacharbrackright}{\kern0pt}\ \isavar{c}\ \isaconst{gmlNat}{\isacharparenright}{\kern0pt}\ {\isasymLongrightarrow}\ {\isasymemptyset}\ {\isasymturnstile}\ \isaconst{dper}\ \isaconst{DN}\ {\isacharparenleft}{\kern0pt}\isaconst{gmkC}\ {\isacharparenleft}{\kern0pt}\isaconst{gms{\isacharunderscore}{\kern0pt}erO}\ \isavar{c}{\isacharparenright}{\kern0pt}\ {\isacharbrackleft}{\kern0pt}{\isacharbrackright}{\kern0pt}{\isacharparenright}{\kern0pt}\ {\isacharparenleft}{\kern0pt}\isaconst{gmkC}\ {\isacharparenleft}{\kern0pt}\isaconst{gms{\isacharunderscore}{\kern0pt}erO}\ \isavar{c}{\isacharparenright}{\kern0pt}\ {\isacharbrackleft}{\kern0pt}{\isacharbrackright}{\kern0pt}{\isacharparenright}{\kern0pt}}%
}%
\SNIP{Hybrids-Paper-Statements:thm:gmk-total-fun+1-0}{%
\isakeywordONE{thm}\isamarkupfalse%
\ gmk{\isacharunderscore}{\kern0pt}total{\isacharunderscore}{\kern0pt}fun%
\isanewline%
}%
\SNIP{Hybrids-Paper-Statements:thm:gmk-total-fun+1-1}{%
\isa{\isaconst{gml{\isacharunderscore}{\kern0pt}derP}\ {\isacharparenleft}{\kern0pt}\isaconst{JEl}\ {\isacharbrackleft}{\kern0pt}{\isacharbrackright}{\kern0pt}\ \isavar{f}\ \isaconst{gpg{\isacharunderscore}{\kern0pt}ctl{\isacharunderscore}{\kern0pt}PiNN}{\isacharparenright}{\kern0pt}\ {\isasymLongrightarrow}\ {\isasymemptyset}\ {\isasymturnstile}\ \isaconst{dper}\ \isaconst{DN}\ {\isacharparenleft}{\kern0pt}\isaconst{cmApp}\ {\isacharparenleft}{\kern0pt}\isaconst{gmkC}\ {\isacharparenleft}{\kern0pt}\isaconst{gms{\isacharunderscore}{\kern0pt}erO}\ \isavar{f}{\isacharparenright}{\kern0pt}\ {\isacharbrackleft}{\kern0pt}{\isacharbrackright}{\kern0pt}{\isacharparenright}{\kern0pt}\ {\isacharparenleft}{\kern0pt}\isaconst{cmNum}\ {\isacharparenleft}{\kern0pt}\isactrlbold n\isavar{m}{\isacharparenright}{\kern0pt}{\isacharparenright}{\kern0pt}{\isacharparenright}{\kern0pt}\ {\isacharparenleft}{\kern0pt}\isaconst{cmApp}\ {\isacharparenleft}{\kern0pt}\isaconst{gmkC}\ {\isacharparenleft}{\kern0pt}\isaconst{gms{\isacharunderscore}{\kern0pt}erO}\ \isavar{f}{\isacharparenright}{\kern0pt}\ {\isacharbrackleft}{\kern0pt}{\isacharbrackright}{\kern0pt}{\isacharparenright}{\kern0pt}\ {\isacharparenleft}{\kern0pt}\isaconst{cmNum}\ {\isacharparenleft}{\kern0pt}\isactrlbold n\isavar{m}{\isacharparenright}{\kern0pt}{\isacharparenright}{\kern0pt}{\isacharparenright}{\kern0pt}}%
}%
\SNIP{Hybrids-Paper-Statements:thm:gmk-codeval-N+1-0}{%
\isakeywordONE{thm}\isamarkupfalse%
\ gmk{\isacharunderscore}{\kern0pt}codeval{\isacharunderscore}{\kern0pt}N%
\isanewline%
}%
\SNIP{Hybrids-Paper-Statements:thm:gmk-codeval-N+1-1}{%
\isa{\isaconst{gml{\isacharunderscore}{\kern0pt}derP}\ {\isacharparenleft}{\kern0pt}\isaconst{JEl}\ {\isacharbrackleft}{\kern0pt}{\isacharbrackright}{\kern0pt}\ \isavar{c}\ \isaconst{gmlNat}{\isacharparenright}{\kern0pt}\ {\isasymLongrightarrow}\ {\isasymexists}{\isacharbang}{\kern0pt}\isabound{n}{\isachardot}{\kern0pt}\ {\isasymemptyset}\ {\isasymturnstile}\ \isaconst{cmVal}\ {\isacharparenleft}{\kern0pt}\isaconst{gmkC}\ {\isacharparenleft}{\kern0pt}\isaconst{gms{\isacharunderscore}{\kern0pt}erO}\ \isavar{c}{\isacharparenright}{\kern0pt}\ {\isacharbrackleft}{\kern0pt}{\isacharbrackright}{\kern0pt}{\isacharparenright}{\kern0pt}\ {\isacharparenleft}{\kern0pt}\isactrlbold n\isabound{n}{\isacharparenright}{\kern0pt}}%
}%
\SNIP{Hybrids-Paper-Statements:thm:gmk-codeval-fun+1-0}{%
\isakeywordONE{thm}\isamarkupfalse%
\ gmk{\isacharunderscore}{\kern0pt}codeval{\isacharunderscore}{\kern0pt}fun%
\isanewline%
}%
\SNIP{Hybrids-Paper-Statements:thm:gmk-codeval-fun+1-1}{%
\isa{\isaconst{gml{\isacharunderscore}{\kern0pt}derP}\ {\isacharparenleft}{\kern0pt}\isaconst{JEl}\ {\isacharbrackleft}{\kern0pt}{\isacharbrackright}{\kern0pt}\ \isavar{f}\ \isaconst{gpg{\isacharunderscore}{\kern0pt}ctl{\isacharunderscore}{\kern0pt}PiNN}{\isacharparenright}{\kern0pt}\ {\isasymLongrightarrow}\ {\isasymexists}{\isacharbang}{\kern0pt}\isabound{n}{\isachardot}{\kern0pt}\ {\isasymemptyset}\ {\isasymturnstile}\ \isaconst{cmVal}\ {\isacharparenleft}{\kern0pt}\isaconst{cmApp}\ {\isacharparenleft}{\kern0pt}\isaconst{gmkC}\ {\isacharparenleft}{\kern0pt}\isaconst{gms{\isacharunderscore}{\kern0pt}erO}\ \isavar{f}{\isacharparenright}{\kern0pt}\ {\isacharbrackleft}{\kern0pt}{\isacharbrackright}{\kern0pt}{\isacharparenright}{\kern0pt}\ {\isacharparenleft}{\kern0pt}\isaconst{cmNum}\ {\isacharparenleft}{\kern0pt}\isactrlbold n\isavar{m}{\isacharparenright}{\kern0pt}{\isacharparenright}{\kern0pt}{\isacharparenright}{\kern0pt}\ {\isacharparenleft}{\kern0pt}\isactrlbold n\isabound{n}{\isacharparenright}{\kern0pt}}%
}%
\SNIP{Hybrids-Paper-Statements:thm:gmk-consistent+1-0}{%
\isakeywordONE{thm}\isamarkupfalse%
\ gmk{\isacharunderscore}{\kern0pt}consistent%
\isanewline%
}%
\SNIP{Hybrids-Paper-Statements:thm:gmk-consistent+1-1}{%
\isa{{\isasymnot}\ \isaconst{gml{\isacharunderscore}{\kern0pt}derP}\ {\isacharparenleft}{\kern0pt}\isaconst{JEl}\ {\isacharbrackleft}{\kern0pt}{\isacharbrackright}{\kern0pt}\ \isavar{c}\ {\isacharparenleft}{\kern0pt}\isaconst{gmlFin}\ {\isadigit{0}}{\isacharparenright}{\kern0pt}{\isacharparenright}{\kern0pt}\isasep\isanewline%
}%
\SNIP{Hybrids-Paper-Statements:thm:gmk-consistent+1-2}{%
{\isasymnot}\ \isaconst{gml{\isacharunderscore}{\kern0pt}derP}\ {\isacharparenleft}{\kern0pt}\isaconst{JElEq}\ {\isacharbrackleft}{\kern0pt}{\isacharbrackright}{\kern0pt}\ \isaconst{gmlZero}\ {\isacharparenleft}{\kern0pt}\isaconst{gmlSuc}\ \isaconst{gmlZero}{\isacharparenright}{\kern0pt}\ \isaconst{gmlNat}{\isacharparenright}{\kern0pt}}%
}%
\SNIP{Hybrids-Paper-Statements:thm:gmk-smith+1-0}{%
\isakeywordONE{thm}\isamarkupfalse%
\ gmk{\isacharunderscore}{\kern0pt}smith%
\isanewline%
}%
\SNIP{Hybrids-Paper-Statements:thm:gmk-smith+1-1}{%
\isa{{\isasymlbrakk}\isaconst{gml{\isacharunderscore}{\kern0pt}derP}\ \isavar{J}{\isacharsemicolon}{\kern0pt}\ \isaconst{gmk{\isacharunderscore}{\kern0pt}vctx}\ {\isacharparenleft}{\kern0pt}\isaconst{gms{\isacharunderscore}{\kern0pt}gml{\isacharunderscore}{\kern0pt}ctx}\ \isavar{J}{\isacharparenright}{\kern0pt}{\isasymrbrakk}\ {\isasymLongrightarrow}\ \isaconst{gms{\isacharunderscore}{\kern0pt}gml{\isacharunderscore}{\kern0pt}erJ}\ \isaconst{gms{\isacharunderscore}{\kern0pt}sder{\isacharunderscore}{\kern0pt}noU}\ \isavar{J}}%
}%
\SNIP{Hybrids-Paper-Statements:thm:gpg-ctl-no-el-nonpos+1-0}{%
\isakeywordONE{thm}\isamarkupfalse%
\ gpg{\isacharunderscore}{\kern0pt}ctl{\isacharunderscore}{\kern0pt}no{\isacharunderscore}{\kern0pt}el{\isacharunderscore}{\kern0pt}nonpos%
\isanewline%
}%
\SNIP{Hybrids-Paper-Statements:thm:gpg-ctl-no-el-nonpos+1-1}{%
\isa{{\isasymnot}\ \isaconst{gml{\isacharunderscore}{\kern0pt}derP}\ {\isacharparenleft}{\kern0pt}\isaconst{JEl}\ {\isacharbrackleft}{\kern0pt}{\isacharbrackright}{\kern0pt}\ \isavar{f}\ \isaconst{gpg{\isacharunderscore}{\kern0pt}ctl{\isacharunderscore}{\kern0pt}PiF}{\isacharparenright}{\kern0pt}}%
}%
\SNIP{Hybrids-Paper-Statements:thm:gmk-total-fun-all+1-0}{%
\isakeywordONE{thm}\isamarkupfalse%
\ gmk{\isacharunderscore}{\kern0pt}total{\isacharunderscore}{\kern0pt}fun{\isacharunderscore}{\kern0pt}all%
\isanewline%
}%
\SNIP{Hybrids-Paper-Statements:thm:gmk-total-fun-all+1-1}{%
\isa{\isaconst{gml{\isacharunderscore}{\kern0pt}derP}\ {\isacharparenleft}{\kern0pt}\isaconst{JEl}\ {\isacharbrackleft}{\kern0pt}{\isacharbrackright}{\kern0pt}\ \isavar{f}\ \isaconst{gpg{\isacharunderscore}{\kern0pt}ctl{\isacharunderscore}{\kern0pt}PiNN}{\isacharparenright}{\kern0pt}\ {\isasymLongrightarrow}\ {\isasymemptyset}\ {\isasymturnstile}\ \isactrlbold A\ \isactrlbold {\isasymcdot}\ {\isacharparenleft}{\kern0pt}\isactrlbold {\isasymlambda}\isaconst{dper}\ \isaconst{DN}\ {\isacharparenleft}{\kern0pt}\isaconst{cmApp}\ {\isacharparenleft}{\kern0pt}\isaconst{gmkC}\ {\isacharparenleft}{\kern0pt}\isaconst{gms{\isacharunderscore}{\kern0pt}erO}\ \isavar{f}{\isacharparenright}{\kern0pt}\ {\isacharbrackleft}{\kern0pt}{\isacharbrackright}{\kern0pt}{\isacharparenright}{\kern0pt}\ {\isacharparenleft}{\kern0pt}\isaconst{cmNum}\ \isactrlbold v\isactrlsub {\isadigit{0}}{\isacharparenright}{\kern0pt}{\isacharparenright}{\kern0pt}\ {\isacharparenleft}{\kern0pt}\isaconst{cmApp}\ {\isacharparenleft}{\kern0pt}\isaconst{gmkC}\ {\isacharparenleft}{\kern0pt}\isaconst{gms{\isacharunderscore}{\kern0pt}erO}\ \isavar{f}{\isacharparenright}{\kern0pt}\ {\isacharbrackleft}{\kern0pt}{\isacharbrackright}{\kern0pt}{\isacharparenright}{\kern0pt}\ {\isacharparenleft}{\kern0pt}\isaconst{cmNum}\ \isactrlbold v\isactrlsub {\isadigit{0}}{\isacharparenright}{\kern0pt}{\isacharparenright}{\kern0pt}{\isacharparenright}{\kern0pt}}%
}%
\SNIP{Hybrids-Paper-Statements:thm:pgf-adr-gsem-sound+1-0}{%
\isakeywordONE{thm}\isamarkupfalse%
\ pgf{\isacharunderscore}{\kern0pt}adr{\isacharunderscore}{\kern0pt}gsem{\isacharunderscore}{\kern0pt}sound%
\isanewline%
}%
\SNIP{Hybrids-Paper-Statements:thm:pgf-adr-gsem-sound+1-1}{%
\isa{\isaconst{gsem{\isacharunderscore}{\kern0pt}sound}\ \isaconst{adr{\isacharunderscore}{\kern0pt}derives}\ \isaconst{adr{\isacharunderscore}{\kern0pt}step}}%
}%
\SNIP{Hybrids-Paper-Statements:thm:pgf-adi-gsem-sound+1-0}{%
\isakeywordONE{thm}\isamarkupfalse%
\ pgf{\isacharunderscore}{\kern0pt}adi{\isacharunderscore}{\kern0pt}gsem{\isacharunderscore}{\kern0pt}sound%
\isanewline%
}%
\SNIP{Hybrids-Paper-Statements:thm:pgf-adi-gsem-sound+1-1}{%
\isa{\isaconst{gsem{\isacharunderscore}{\kern0pt}sound}\ \isaconst{adi{\isacharunderscore}{\kern0pt}derives}\ {\isacharparenleft}{\kern0pt}{\isasymlambda}\isabound{P}\ \isabound{H}\ \isabound{c}{\isachardot}{\kern0pt}\ \isaconst{gfixStep}\ \isabound{P}\ \isabound{H}\ \isabound{c}\ {\isasymor}\ \isaconst{adi{\isacharunderscore}{\kern0pt}step}\ \isabound{P}\ \isabound{H}\ \isabound{c}{\isacharparenright}{\kern0pt}}%
}%
\SNIP{Hybrids-Paper-Statements:thm:pgf-adr-disj-prop+1-0}{%
\isakeywordONE{thm}\isamarkupfalse%
\ pgf{\isacharunderscore}{\kern0pt}adr{\isacharunderscore}{\kern0pt}disj{\isacharunderscore}{\kern0pt}prop%
\isanewline%
}%
\SNIP{Hybrids-Paper-Statements:thm:pgf-adr-disj-prop+1-1}{%
\isa{\isaconst{prf{\isacharunderscore}{\kern0pt}derives{\isachardot}{\kern0pt}entails}\ \isaconst{adr{\isacharunderscore}{\kern0pt}derives}\ {\isasymemptyset}\ {\isacharparenleft}{\kern0pt}\isavar{a}\ \isactrlbold {\isasymor}\ \isavar{b}{\isacharparenright}{\kern0pt}\ {\isasymLongrightarrow}\ \isaconst{prf{\isacharunderscore}{\kern0pt}derives{\isachardot}{\kern0pt}entails}\ \isaconst{adr{\isacharunderscore}{\kern0pt}derives}\ {\isasymemptyset}\ \isavar{a}\ {\isasymor}\ \isaconst{prf{\isacharunderscore}{\kern0pt}derives{\isachardot}{\kern0pt}entails}\ \isaconst{adr{\isacharunderscore}{\kern0pt}derives}\ {\isasymemptyset}\ \isavar{b}}%
}%
\SNIP{Hybrids-Paper-Statements:thm:pgf-adr-not-all-witness+1-0}{%
\isakeywordONE{thm}\isamarkupfalse%
\ pgf{\isacharunderscore}{\kern0pt}adr{\isacharunderscore}{\kern0pt}not{\isacharunderscore}{\kern0pt}all{\isacharunderscore}{\kern0pt}witness%
\isanewline%
}%
\SNIP{Hybrids-Paper-Statements:thm:pgf-adr-not-all-witness+1-1}{%
\isa{\isaconst{prf{\isacharunderscore}{\kern0pt}derives{\isachardot}{\kern0pt}entails}\ \isaconst{adr{\isacharunderscore}{\kern0pt}derives}\ {\isasymemptyset}\ {\isacharparenleft}{\kern0pt}\isactrlbold {\isasymnot}\isactrlbold A\ \isactrlbold {\isasymcdot}\ \isavar{u}{\isacharparenright}{\kern0pt}\ {\isasymLongrightarrow}\ {\isasymexists}\isabound{n}{\isachardot}{\kern0pt}\ \isaconst{prf{\isacharunderscore}{\kern0pt}derives{\isachardot}{\kern0pt}entails}\ \isaconst{adr{\isacharunderscore}{\kern0pt}derives}\ {\isasymemptyset}\ {\isacharparenleft}{\kern0pt}\isactrlbold {\isasymnot}\isavar{u}\ \isactrlbold {\isasymcdot}\ {\isacharparenleft}{\kern0pt}\isactrlbold n\isabound{n}{\isacharparenright}{\kern0pt}{\isacharparenright}{\kern0pt}}%
}%
\SNIP{Hybrids-Paper-Statements:thm:pgf-adr-no-fict+1-0}{%
\isakeywordONE{thm}\isamarkupfalse%
\ pgf{\isacharunderscore}{\kern0pt}adr{\isacharunderscore}{\kern0pt}no{\isacharunderscore}{\kern0pt}fict%
\isanewline%
}%
\SNIP{Hybrids-Paper-Statements:thm:pgf-adr-no-fict+1-1}{%
\isa{{\isasymnot}\ \isaconst{kst{\isacharunderscore}{\kern0pt}fict}\ {\isacharparenleft}{\kern0pt}\isaconst{prf{\isacharunderscore}{\kern0pt}derives{\isachardot}{\kern0pt}entails}\ \isaconst{adr{\isacharunderscore}{\kern0pt}derives}{\isacharparenright}{\kern0pt}\ \isavar{{\isasymphi}}}%
}%
\SNIP{Hybrids-Paper-Statements:thm:pgf-rga-hcMem-undecided+1-0}{%
\isakeywordONE{thm}\isamarkupfalse%
\ pgf{\isacharunderscore}{\kern0pt}rga{\isacharunderscore}{\kern0pt}hcMem{\isacharunderscore}{\kern0pt}undecided%
\isanewline%
}%
\SNIP{Hybrids-Paper-Statements:thm:pgf-rga-hcMem-undecided+1-1}{%
\isa{{\isasymexists}\isabound{x}{\isachardot}{\kern0pt}\ {\isasymnot}\ {\isasymemptyset}\ {\isasymturnstile}\ \isaconst{hcMem}\ \isactrlbold {\isadigit{0}}\ {\isacharparenleft}{\kern0pt}\isaconst{pgfC}\ {\isacharparenleft}{\kern0pt}\isactrlbold n\isabound{x}{\isacharparenright}{\kern0pt}{\isacharparenright}{\kern0pt}\ \isactrlbold B\ {\isasymand}\ {\isasymnot}\ \isaconst{pg{\isacharunderscore}{\kern0pt}cert}\ {\isacharparenleft}{\kern0pt}{\isasymturnstile}{\isacharparenright}{\kern0pt}\ \isaconst{pgfFam}}%
}%
\SNIP{Hybrids-Paper-Statements:thm:pgf-iga-hcMem-undecided+1-0}{%
\isakeywordONE{thm}\isamarkupfalse%
\ pgf{\isacharunderscore}{\kern0pt}iga{\isacharunderscore}{\kern0pt}hcMem{\isacharunderscore}{\kern0pt}undecided%
\isanewline%
}%
\SNIP{Hybrids-Paper-Statements:thm:pgf-iga-hcMem-undecided+1-1}{%
\isa{{\isasymexists}\isabound{x}{\isachardot}{\kern0pt}\ {\isasymnot}\ \isaconst{prf{\isacharunderscore}{\kern0pt}derives{\isachardot}{\kern0pt}entails}\ \isaconst{gi{\isachardot}{\kern0pt}derives}\ {\isasymemptyset}\ {\isacharparenleft}{\kern0pt}\isaconst{hcMem}\ \isactrlbold {\isadigit{0}}\ {\isacharparenleft}{\kern0pt}\isaconst{pgfC}\ {\isacharparenleft}{\kern0pt}\isactrlbold n\isabound{x}{\isacharparenright}{\kern0pt}{\isacharparenright}{\kern0pt}\ \isactrlbold B{\isacharparenright}{\kern0pt}\ {\isasymand}\ {\isasymnot}\ \isaconst{pg{\isacharunderscore}{\kern0pt}cert}\ {\isacharparenleft}{\kern0pt}\isaconst{prf{\isacharunderscore}{\kern0pt}derives{\isachardot}{\kern0pt}entails}\ \isaconst{gi{\isachardot}{\kern0pt}derives}{\isacharparenright}{\kern0pt}\ \isaconst{pgfFam}}%
}%
\SNIP{Hybrids-Paper-Statements:thm:pgf2-rga-hcMem-undecided+1-0}{%
\isakeywordONE{thm}\isamarkupfalse%
\ pgf{\isadigit{2}}{\isacharunderscore}{\kern0pt}rga{\isacharunderscore}{\kern0pt}hcMem{\isacharunderscore}{\kern0pt}undecided%
\isanewline%
}%
\SNIP{Hybrids-Paper-Statements:thm:pgf2-rga-hcMem-undecided+1-1}{%
\isa{{\isasymexists}\isabound{x}{\isachardot}{\kern0pt}\ \isabound{x}\ {\isasymin}\ {\isacharminus}{\kern0pt}\ \isaconst{diagK}\ {\isasymand}\ {\isasymnot}\ {\isasymemptyset}\ {\isasymturnstile}\ \isaconst{hcMem}\ \isaconst{hcEmpty}\ {\isacharparenleft}{\kern0pt}\isaconst{pgfC{\isadigit{2}}}\ {\isacharparenleft}{\kern0pt}\isactrlbold n\isabound{x}{\isacharparenright}{\kern0pt}{\isacharparenright}{\kern0pt}\ \isactrlbold B\ {\isasymand}\ {\isasymemptyset}\ {\isasymturnstile}\ \isaconst{trmHC}\ \isactrlbold {\isasymcdot}\ \isaconst{hcEmpty}\ {\isasymand}\ {\isasymemptyset}\ {\isasymturnstile}\ \isaconst{trmHC}\ \isactrlbold {\isasymcdot}\ \isaconst{pgfC{\isadigit{2}}}\ {\isacharparenleft}{\kern0pt}\isactrlbold n\isabound{x}{\isacharparenright}{\kern0pt}\ {\isasymand}\ {\isasymnot}\ \isaconst{pg{\isacharunderscore}{\kern0pt}cert}\ {\isacharparenleft}{\kern0pt}{\isasymturnstile}{\isacharparenright}{\kern0pt}\ \isaconst{pgfFam{\isadigit{2}}}}%
}%
\SNIP{Hybrids-Paper-Statements:thm:pgf2-iga-hcMem-undecided+1-0}{%
\isakeywordONE{thm}\isamarkupfalse%
\ pgf{\isadigit{2}}{\isacharunderscore}{\kern0pt}iga{\isacharunderscore}{\kern0pt}hcMem{\isacharunderscore}{\kern0pt}undecided%
\isanewline%
}%
\SNIP{Hybrids-Paper-Statements:thm:pgf2-iga-hcMem-undecided+1-1}{%
\isa{{\isasymexists}\isabound{x}{\isachardot}{\kern0pt}\ \isabound{x}\ {\isasymin}\ {\isacharminus}{\kern0pt}\ \isaconst{diagK}\ {\isasymand}\ {\isasymnot}\ \isaconst{prf{\isacharunderscore}{\kern0pt}derives{\isachardot}{\kern0pt}entails}\ \isaconst{gi{\isachardot}{\kern0pt}derives}\ {\isasymemptyset}\ {\isacharparenleft}{\kern0pt}\isaconst{hcMem}\ \isaconst{hcEmpty}\ {\isacharparenleft}{\kern0pt}\isaconst{pgfC{\isadigit{2}}}\ {\isacharparenleft}{\kern0pt}\isactrlbold n\isabound{x}{\isacharparenright}{\kern0pt}{\isacharparenright}{\kern0pt}\ \isactrlbold B{\isacharparenright}{\kern0pt}\ {\isasymand}\ \isaconst{prf{\isacharunderscore}{\kern0pt}derives{\isachardot}{\kern0pt}entails}\ \isaconst{gi{\isachardot}{\kern0pt}derives}\ {\isasymemptyset}\ {\isacharparenleft}{\kern0pt}\isaconst{trmHC}\ \isactrlbold {\isasymcdot}\ \isaconst{hcEmpty}{\isacharparenright}{\kern0pt}\ {\isasymand}\ \isaconst{prf{\isacharunderscore}{\kern0pt}derives{\isachardot}{\kern0pt}entails}\ \isaconst{gi{\isachardot}{\kern0pt}derives}\ {\isasymemptyset}\ {\isacharparenleft}{\kern0pt}\isaconst{trmHC}\ \isactrlbold {\isasymcdot}\ \isaconst{pgfC{\isadigit{2}}}\ {\isacharparenleft}{\kern0pt}\isactrlbold n\isabound{x}{\isacharparenright}{\kern0pt}{\isacharparenright}{\kern0pt}\ {\isasymand}\ {\isasymnot}\ \isaconst{pg{\isacharunderscore}{\kern0pt}cert}\ {\isacharparenleft}{\kern0pt}\isaconst{prf{\isacharunderscore}{\kern0pt}derives{\isachardot}{\kern0pt}entails}\ \isaconst{gi{\isachardot}{\kern0pt}derives}{\isacharparenright}{\kern0pt}\ \isaconst{pgfFam{\isadigit{2}}}}%
}%
\SNIP{Hybrids-Paper-Statements:thm:adr-separation+1-0}{%
\isakeywordONE{thm}\isamarkupfalse%
\ adr{\isacharunderscore}{\kern0pt}separation%
\isanewline%
}%
\SNIP{Hybrids-Paper-Statements:thm:adr-separation+1-1}{%
\isa{{\isasymnot}\ {\isasymemptyset}\ {\isasymturnstile}\ \isaconst{ConRGA}\ {\isasymand}\ \isaconst{prf{\isacharunderscore}{\kern0pt}derives{\isachardot}{\kern0pt}entails}\ \isaconst{adr{\isacharunderscore}{\kern0pt}derives}\ {\isasymemptyset}\ \isaconst{ConRGA}\ {\isasymand}\ {\isacharparenleft}{\kern0pt}{\isasymforall}\isabound{{\isasymGamma}}\ \isabound{c}{\isachardot}{\kern0pt}\ \isabound{{\isasymGamma}}\ {\isasymturnstile}\ \isabound{c}\ {\isasymlongrightarrow}\ \isaconst{prf{\isacharunderscore}{\kern0pt}derives{\isachardot}{\kern0pt}entails}\ \isaconst{adr{\isacharunderscore}{\kern0pt}derives}\ \isabound{{\isasymGamma}}\ \isabound{c}{\isacharparenright}{\kern0pt}\ {\isasymand}\ {\isasymnot}\ \isaconst{prf{\isacharunderscore}{\kern0pt}derives{\isachardot}{\kern0pt}entails}\ \isaconst{adr{\isacharunderscore}{\kern0pt}derives}\ {\isasymemptyset}\ {\isacharparenleft}{\kern0pt}\isactrlbold {\isadigit{0}}\ \isactrlbold {\isacharequal}{\kern0pt}\ \isactrlbold {\isadigit{1}}{\isacharparenright}{\kern0pt}}%
}%
\SNIP{Hybrids-Paper-Statements:thm:adi-ConIGA+1-0}{%
\isakeywordONE{thm}\isamarkupfalse%
\ adi{\isacharunderscore}{\kern0pt}ConIGA%
\isanewline%
}%
\SNIP{Hybrids-Paper-Statements:thm:adi-ConIGA+1-1}{%
\isa{\isaconst{prf{\isacharunderscore}{\kern0pt}derives{\isachardot}{\kern0pt}entails}\ \isaconst{adi{\isacharunderscore}{\kern0pt}derives}\ {\isasymemptyset}\ \isaconst{ConIGA}}%
}%
\SNIP{Hybrids-Paper-Statements:thm:adi-ConRGA+1-0}{%
\isakeywordONE{thm}\isamarkupfalse%
\ adi{\isacharunderscore}{\kern0pt}ConRGA%
\isanewline%
}%
\SNIP{Hybrids-Paper-Statements:thm:adi-ConRGA+1-1}{%
\isa{\isaconst{prf{\isacharunderscore}{\kern0pt}derives{\isachardot}{\kern0pt}entails}\ \isaconst{adi{\isacharunderscore}{\kern0pt}derives}\ {\isasymemptyset}\ \isaconst{ConRGA}}%
}%
\SNIP{Hybrids-Paper-Statements:thm:adi-separation-RGA+1-0}{%
\isakeywordONE{thm}\isamarkupfalse%
\ adi{\isacharunderscore}{\kern0pt}separation{\isacharunderscore}{\kern0pt}RGA%
\isanewline%
}%
\SNIP{Hybrids-Paper-Statements:thm:adi-separation-RGA+1-1}{%
\isa{{\isasymnot}\ {\isasymemptyset}\ {\isasymturnstile}\ \isaconst{ConRGA}\ {\isasymand}\ \isaconst{prf{\isacharunderscore}{\kern0pt}derives{\isachardot}{\kern0pt}entails}\ \isaconst{adi{\isacharunderscore}{\kern0pt}derives}\ {\isasymemptyset}\ \isaconst{ConRGA}\ {\isasymand}\ {\isacharparenleft}{\kern0pt}{\isasymforall}\isabound{{\isasymGamma}}\ \isabound{c}{\isachardot}{\kern0pt}\ \isabound{{\isasymGamma}}\ {\isasymturnstile}\ \isabound{c}\ {\isasymlongrightarrow}\ \isaconst{prf{\isacharunderscore}{\kern0pt}derives{\isachardot}{\kern0pt}entails}\ \isaconst{adi{\isacharunderscore}{\kern0pt}derives}\ \isabound{{\isasymGamma}}\ \isabound{c}{\isacharparenright}{\kern0pt}\ {\isasymand}\ {\isacharparenleft}{\kern0pt}{\isasymforall}\isabound{{\isasymGamma}}\ \isabound{c}{\isachardot}{\kern0pt}\ \isaconst{prf{\isacharunderscore}{\kern0pt}derives{\isachardot}{\kern0pt}entails}\ \isaconst{gi{\isachardot}{\kern0pt}derives}\ \isabound{{\isasymGamma}}\ \isabound{c}\ {\isasymlongrightarrow}\ \isaconst{prf{\isacharunderscore}{\kern0pt}derives{\isachardot}{\kern0pt}entails}\ \isaconst{adi{\isacharunderscore}{\kern0pt}derives}\ \isabound{{\isasymGamma}}\ \isabound{c}{\isacharparenright}{\kern0pt}\ {\isasymand}\ {\isasymnot}\ \isaconst{prf{\isacharunderscore}{\kern0pt}derives{\isachardot}{\kern0pt}entails}\ \isaconst{adi{\isacharunderscore}{\kern0pt}derives}\ {\isasymemptyset}\ {\isacharparenleft}{\kern0pt}\isactrlbold {\isadigit{0}}\ \isactrlbold {\isacharequal}{\kern0pt}\ \isactrlbold {\isadigit{1}}{\isacharparenright}{\kern0pt}}%
}%
\SNIP{Hybrids-Paper-Statements:thm:oga-no-witness-property+1-0}{%
\isakeywordONE{thm}\isamarkupfalse%
\ oga{\isacharunderscore}{\kern0pt}no{\isacharunderscore}{\kern0pt}witness{\isacharunderscore}{\kern0pt}property%
\isanewline%
}%
\SNIP{Hybrids-Paper-Statements:thm:oga-no-witness-property+1-1}{%
\isa{\isaconst{prf{\isacharunderscore}{\kern0pt}derives{\isachardot}{\kern0pt}entails}\ \isaconst{oga{\isachardot}{\kern0pt}derives}\ {\isasymemptyset}\ {\isacharparenleft}{\kern0pt}\isaconst{exq}\ \isaconst{ex{\isacharunderscore}{\kern0pt}psiO}{\isacharparenright}{\kern0pt}\ {\isasymand}\ {\isacharparenleft}{\kern0pt}{\isasymforall}\isabound{n}{\isachardot}{\kern0pt}\ {\isasymnot}\ \isaconst{prf{\isacharunderscore}{\kern0pt}derives{\isachardot}{\kern0pt}entails}\ \isaconst{oga{\isachardot}{\kern0pt}derives}\ {\isasymemptyset}\ {\isacharparenleft}{\kern0pt}\isaconst{bsub}\ {\isacharparenleft}{\kern0pt}\isactrlbold n\isabound{n}{\isacharparenright}{\kern0pt}\ \isaconst{ex{\isacharunderscore}{\kern0pt}psiO}{\isacharparenright}{\kern0pt}{\isacharparenright}{\kern0pt}}%
}%
\SNIP{Hybrids-Paper-Statements:thm:gtg-hf-no-univF+1-0}{%
\isakeywordONE{thm}\isamarkupfalse%
\ gtg{\isacharunderscore}{\kern0pt}hf{\isacharunderscore}{\kern0pt}no{\isacharunderscore}{\kern0pt}univF%
\isanewline%
}%
\SNIP{Hybrids-Paper-Statements:thm:gtg-hf-no-univF+1-1}{%
\isa{{\isasymnot}\ \isaconst{gzf{\isacharunderscore}{\kern0pt}frm{\isachardot}{\kern0pt}gml{\isacharunderscore}{\kern0pt}psat}\ \isaconst{hmem}\ \isavar{{\isasymeta}}\ \isaconst{gml{\isacharunderscore}{\kern0pt}uZF}\ \isaconst{True}}%
}%
\SNIP{Hybrids-Paper-Statements:thm:gtg-zero-fin-not-T+1-0}{%
\isakeywordONE{thm}\isamarkupfalse%
\ gtg{\isacharunderscore}{\kern0pt}zero{\isacharunderscore}{\kern0pt}fin{\isacharunderscore}{\kern0pt}not{\isacharunderscore}{\kern0pt}T%
\isanewline%
}%
\SNIP{Hybrids-Paper-Statements:thm:gtg-zero-fin-not-T+1-1}{%
\isa{\isaconst{PInf}\ {\isasymnotin}\ \isavar{gp}\ {\isasymLongrightarrow}\ {\isasymnot}\ \isaconst{gtg{\isacharunderscore}{\kern0pt}ent}\ \isavar{gp}\ {\isacharparenleft}{\kern0pt}\isaconst{TwN}\ {\isadigit{0}}{\isacharparenright}{\kern0pt}\ {\isacharbraceleft}{\kern0pt}{\isacharbar}{\kern0pt}{\isacharbar}{\kern0pt}{\isacharbraceright}{\kern0pt}\ {\isacharparenleft}{\kern0pt}\isaconst{gset{\isacharunderscore}{\kern0pt}ops{\isachardot}{\kern0pt}gtg{\isacharunderscore}{\kern0pt}T}\ \isaconst{gzEq}\ \isaconst{gzMem}\ \isaconst{gzAll}\ \isavar{k}{\isacharparenright}{\kern0pt}}%
}%
\SNIP{Hybrids-Paper-Statements:thm:gtg-zero-fin-not-A+1-0}{%
\isakeywordONE{thm}\isamarkupfalse%
\ gtg{\isacharunderscore}{\kern0pt}zero{\isacharunderscore}{\kern0pt}fin{\isacharunderscore}{\kern0pt}not{\isacharunderscore}{\kern0pt}A%
\isanewline%
}%
\SNIP{Hybrids-Paper-Statements:thm:gtg-zero-fin-not-A+1-1}{%
\isa{\isaconst{PInf}\ {\isasymnotin}\ \isavar{gp}\ {\isasymLongrightarrow}\ {\isasymnot}\ \isaconst{gtg{\isacharunderscore}{\kern0pt}ent}\ \isavar{gp}\ {\isacharparenleft}{\kern0pt}\isaconst{TwN}\ {\isadigit{0}}{\isacharparenright}{\kern0pt}\ {\isacharbraceleft}{\kern0pt}{\isacharbar}{\kern0pt}{\isacharbar}{\kern0pt}{\isacharbraceright}{\kern0pt}\ {\isacharparenleft}{\kern0pt}\isaconst{gset{\isacharunderscore}{\kern0pt}ops{\isachardot}{\kern0pt}gtg{\isacharunderscore}{\kern0pt}A}\ \isaconst{gzEq}\ \isaconst{gzMem}\ \isaconst{gzAll}{\isacharparenright}{\kern0pt}}%
}%
\SNIP{Hybrids-Paper-Statements:thm:gtg-zero-fin-not-exUF+1-0}{%
\isakeywordONE{thm}\isamarkupfalse%
\ gtg{\isacharunderscore}{\kern0pt}zero{\isacharunderscore}{\kern0pt}fin{\isacharunderscore}{\kern0pt}not{\isacharunderscore}{\kern0pt}exUF%
\isanewline%
}%
\SNIP{Hybrids-Paper-Statements:thm:gtg-zero-fin-not-exUF+1-1}{%
\isa{\isaconst{PInf}\ {\isasymnotin}\ \isavar{gp}\ {\isasymLongrightarrow}\ {\isasymnot}\ \isaconst{gzf{\isacharunderscore}{\kern0pt}ent}\ \isavar{gp}\ {\isacharbraceleft}{\kern0pt}{\isacharbar}{\kern0pt}{\isacharbar}{\kern0pt}{\isacharbraceright}{\kern0pt}\ \isaconst{gtg{\isacharunderscore}{\kern0pt}exUF}}%
}%
\SNIP{Hybrids-Paper-Statements:thm:gtgc-tbl-def+1-0}{%
\isakeywordONE{thm}\isamarkupfalse%
\ gtgc{\isacharunderscore}{\kern0pt}tbl{\isacharunderscore}{\kern0pt}def%
\isanewline%
}%
\SNIP{Hybrids-Paper-Statements:thm:gtgc-tbl-def+1-1}{%
\isa{\isaconst{gtgc{\isacharunderscore}{\kern0pt}tbl}\ \isavar{Ps}\ {\isasymequiv}\ \isaconst{map}\ \isaconst{cz{\isacharunderscore}{\kern0pt}sgIdx}\ {\isacharparenleft}{\kern0pt}{\isacharparenleft}{\kern0pt}{\isacharparenleft}{\kern0pt}\isaconst{cz{\isacharunderscore}{\kern0pt}tbl{\isadigit{1}}{\isadigit{7}}X}\ {\isacharat}{\kern0pt}\ \isaconst{cz{\isacharunderscore}{\kern0pt}axBlkX}{\isacharparenright}{\kern0pt}\ {\isacharat}{\kern0pt}\ {\isacharbrackleft}{\kern0pt}\isaconst{cz{\isacharunderscore}{\kern0pt}axIdx}\ {\isacharparenleft}{\kern0pt}\isaconst{zf{\isacharunderscore}{\kern0pt}syntax{\isachardot}{\kern0pt}zf{\isacharunderscore}{\kern0pt}ac}\ {\isasymlbrace}\isaconst{roNot}{\isasymrbrace}\ {\isasymlbrace}\isaconst{roOr}{\isasymrbrace}\ {\isasymlbrace}\isaconst{roEq}{\isasymrbrace}\ {\isadigit{1}}{\isadigit{0}}\ {\isadigit{1}}{\isadigit{1}}{\isacharparenright}{\kern0pt}{\isacharbrackright}{\kern0pt}{\isacharparenright}{\kern0pt}\ {\isacharat}{\kern0pt}\ \isaconst{map}\ \isaconst{cz{\isacharunderscore}{\kern0pt}axIdx}\ \isavar{Ps}{\isacharparenright}{\kern0pt}}%
}%
\SNIP{Hybrids-Paper-Statements:thm:gtgc-accept-badE+1-0}{%
\isakeywordONE{thm}\isamarkupfalse%
\ gtgc{\isacharunderscore}{\kern0pt}accept{\isacharunderscore}{\kern0pt}badE%
\isanewline%
}%
\SNIP{Hybrids-Paper-Statements:thm:gtgc-accept-badE+1-1}{%
\isa{{\isasymlbrakk}\isaconst{prf{\isacharunderscore}{\kern0pt}derives{\isachardot}{\kern0pt}valid}\ {\isacharparenleft}{\kern0pt}\isaconst{cz{\isacharunderscore}{\kern0pt}DR}\ {\isacharparenleft}{\kern0pt}\isaconst{gtgc{\isacharunderscore}{\kern0pt}rel}\ \isavar{Ps}{\isacharparenright}{\kern0pt}{\isacharparenright}{\kern0pt}\ \isavar{Q}{\isacharsemicolon}{\kern0pt}\ \isavar{Q}\ {\isasymC}{\isasymlbrakk}{\isacharbraceleft}{\kern0pt}{\isacharbar}{\kern0pt}{\isacharbar}{\kern0pt}{\isacharbraceright}{\kern0pt}\ {\isasymturnstile}\ \isactrlbold {\isasymnot}\isactrlbold v\isactrlsub {\isadigit{0}}\ \isactrlbold {\isacharequal}{\kern0pt}\ \isactrlbold v\isactrlsub {\isadigit{0}}{\isasymrbrakk}{\isasymrbrakk}\ {\isasymLongrightarrow}\ {\isasymexists}\isabound{L}{\isachardot}{\kern0pt}\ {\isasymemptyset}\ {\isasymturnstile}\ \isaconst{iChkD}\ {\isacharparenleft}{\kern0pt}\isaconst{drvChkIdxG}\ {\isacharparenleft}{\kern0pt}\isaconst{gtgc{\isacharunderscore}{\kern0pt}tbl}\ \isavar{Ps}{\isacharparenright}{\kern0pt}{\isacharparenright}{\kern0pt}\ {\isacharparenleft}{\kern0pt}\isactrlbold n\isabound{L}{\isacharparenright}{\kern0pt}\ \isaconst{cz{\isacharunderscore}{\kern0pt}badE}}%
}%
\SNIP{Hybrids-Paper-Statements:thm:gtgc-crows-exact+1-0}{%
\isakeywordONE{thm}\isamarkupfalse%
\ gtgc{\isacharunderscore}{\kern0pt}crows{\isacharunderscore}{\kern0pt}exact%
\isanewline%
}%
\SNIP{Hybrids-Paper-Statements:thm:gtgc-crows-exact+1-1}{%
\isa{\isaconst{crows{\isacharunderscore}{\kern0pt}exact}\ {\isacharparenleft}{\kern0pt}\isaconst{gtgc{\isacharunderscore}{\kern0pt}tbl}\ \isavar{Ps}{\isacharparenright}{\kern0pt}\ {\isacharparenleft}{\kern0pt}\isaconst{cz{\isacharunderscore}{\kern0pt}relS{\isacharprime}{\kern0pt}}\ \isaconst{True}\ {\isacharat}{\kern0pt}\ \isaconst{map}\ {\isacharparenleft}{\kern0pt}{\isasymlambda}\isabound{{\isasymphi}}{\isachardot}{\kern0pt}\ \isaconst{cz{\isacharunderscore}{\kern0pt}grd}\ {\isacharparenleft}{\kern0pt}\isaconst{cz{\isacharunderscore}{\kern0pt}rel{\isacharunderscore}{\kern0pt}axC}\ \isabound{{\isasymphi}}{\isacharparenright}{\kern0pt}{\isacharparenright}{\kern0pt}\ \isavar{Ps}{\isacharparenright}{\kern0pt}\ \isaconst{cz{\isacharunderscore}{\kern0pt}ngd}}%
}%
\SNIP{Hybrids-Paper-Statements:context:gzfW-D+1-0}{%
\isakeywordONE{context}\isamarkupfalse%
\ gzfW{\isacharunderscore}{\kern0pt}D%
}%
\SNIP{Hybrids-Paper-Statements:thm:gz-zf-embed-dec+1-0}{%
\isakeywordONE{thm}\isamarkupfalse%
\ gz{\isacharunderscore}{\kern0pt}zf{\isacharunderscore}{\kern0pt}embed{\isacharunderscore}{\kern0pt}dec%
\isanewline%
}%
\SNIP{Hybrids-Paper-Statements:thm:gz-zf-embed-dec+1-1}{%
\isa{{\isasymlbrakk}\isaconst{gzfW{\isacharunderscore}{\kern0pt}D}\ \isavar{sS}\ \isavar{sEq}\ \isavar{sMem}\ \isavar{sAll}\ \isavar{W}\ \isavar{HS}\ \isavar{ent}\ \isavar{sEmp}\ \isavar{sPair}\ \isavar{sUni}\ \isavar{sPow}\ \isavar{sSep}\ \isavar{sRep}\ \isavar{sCh}\ \isavar{sOmg}\ \isavar{Dt}{\isacharsemicolon}{\kern0pt}\ \isaconst{prf{\isacharunderscore}{\kern0pt}derives{\isachardot}{\kern0pt}valid}\ {\isacharparenleft}{\kern0pt}\isaconst{gz{\isacharunderscore}{\kern0pt}zder}\ {\isacharparenleft}{\kern0pt}{\isasymlambda}\isabound{a}{\isachardot}{\kern0pt}\ \isavar{Dt}\ {\isacharparenleft}{\kern0pt}\isaconst{gset{\isacharunderscore}{\kern0pt}ops{\isachardot}{\kern0pt}gz{\isacharunderscore}{\kern0pt}tr}\ \isavar{sEq}\ \isavar{sMem}\ \isavar{sAll}\ \isabound{a}{\isacharparenright}{\kern0pt}{\isacharparenright}{\kern0pt}\ {\isacharparenleft}{\kern0pt}\isaconst{gzfW{\isacharunderscore}{\kern0pt}D{\isachardot}{\kern0pt}gz{\isacharunderscore}{\kern0pt}axD}\ \isavar{sEq}\ \isavar{sMem}\ \isavar{sAll}\ \isavar{Dt}{\isacharparenright}{\kern0pt}\ \isavar{wac}{\isacharparenright}{\kern0pt}\ \isavar{P}{\isacharsemicolon}{\kern0pt}\ \isaconst{zf{\isacharunderscore}{\kern0pt}syntax{\isachardot}{\kern0pt}zz{\isacharunderscore}{\kern0pt}zwf{\isacharunderscore}{\kern0pt}prf}\ {\isasymlbrace}\isaconst{roNot}{\isasymrbrace}\ {\isasymlbrace}\isaconst{roOr}{\isasymrbrace}\ {\isasymlbrace}\isaconst{roEq}{\isasymrbrace}\ {\isadigit{1}}{\isadigit{0}}\ {\isadigit{1}}{\isadigit{1}}\ \isavar{P}{\isacharsemicolon}{\kern0pt}\ \isavar{P}\ {\isasymC}{\isasymlbrakk}\isavar{{\isasymGamma}}\ {\isasymturnstile}\ \isavar{c}{\isasymrbrakk}{\isasymrbrakk}\ {\isasymLongrightarrow}\ \isaconst{gsetW{\isachardot}{\kern0pt}gz{\isacharunderscore}{\kern0pt}J}\ \isavar{sS}\ \isavar{sEq}\ \isavar{sMem}\ \isavar{sAll}\ \isavar{ent}\ \isavar{{\isasymGamma}}\ \isavar{c}}%
}%
\SNIP{Hybrids-Paper-Statements:context:oga+2-0}{%
\isakeywordONE{context}\isamarkupfalse%
\ oga%
}%
\SNIP{Hybrids-Paper-Statements:thm:gz-zf-embed-hf-oga+1-0}{%
\isakeywordONE{thm}\isamarkupfalse%
\ gz{\isacharunderscore}{\kern0pt}zf{\isacharunderscore}{\kern0pt}embed{\isacharunderscore}{\kern0pt}hf{\isacharunderscore}{\kern0pt}oga%
\isanewline%
}%
\SNIP{Hybrids-Paper-Statements:thm:gz-zf-embed-hf-oga+1-1}{%
\isa{{\isasymlbrakk}\isaconst{prf{\isacharunderscore}{\kern0pt}derives{\isachardot}{\kern0pt}valid}\ {\isacharparenleft}{\kern0pt}\isaconst{gz{\isacharunderscore}{\kern0pt}zder}\ {\isacharparenleft}{\kern0pt}{\isasymlambda}{\isacharunderscore}{\kern0pt}{\isachardot}{\kern0pt}\ \isaconst{True}{\isacharparenright}{\kern0pt}\ {\isacharparenleft}{\kern0pt}{\isasymlambda}\isabound{c}{\isachardot}{\kern0pt}\ \isabound{c}\ {\isasymnoteq}\ \isaconst{zf{\isacharunderscore}{\kern0pt}syntax{\isachardot}{\kern0pt}zf{\isacharunderscore}{\kern0pt}inf}\ {\isasymlbrace}\isaconst{roNot}{\isasymrbrace}\ {\isasymlbrace}\isaconst{roOr}{\isasymrbrace}\ {\isasymlbrace}\isaconst{roEq}{\isasymrbrace}\ {\isadigit{1}}{\isadigit{0}}\ {\isadigit{1}}{\isadigit{1}}{\isacharparenright}{\kern0pt}\ \isavar{wac}{\isacharparenright}{\kern0pt}\ \isavar{P}{\isacharsemicolon}{\kern0pt}\ \isaconst{zf{\isacharunderscore}{\kern0pt}syntax{\isachardot}{\kern0pt}zz{\isacharunderscore}{\kern0pt}zwf{\isacharunderscore}{\kern0pt}prf}\ {\isasymlbrace}\isaconst{roNot}{\isasymrbrace}\ {\isasymlbrace}\isaconst{roOr}{\isasymrbrace}\ {\isasymlbrace}\isaconst{roEq}{\isasymrbrace}\ {\isadigit{1}}{\isadigit{0}}\ {\isadigit{1}}{\isadigit{1}}\ \isavar{P}{\isacharsemicolon}{\kern0pt}\ \isavar{P}\ {\isasymC}{\isasymlbrakk}{\isacharbraceleft}{\kern0pt}{\isacharbar}{\kern0pt}{\isacharbar}{\kern0pt}{\isacharbraceright}{\kern0pt}\ {\isasymturnstile}\ \isavar{c}{\isasymrbrakk}{\isacharsemicolon}{\kern0pt}\ {\isasymAnd}\isabound{i}{\isachardot}{\kern0pt}\ {\isasymnot}\ \isaconst{free}\ \isabound{i}\ \isavar{c}{\isasymrbrakk}\ {\isasymLongrightarrow}\ {\isacharbraceleft}{\kern0pt}{\isacharbar}{\kern0pt}{\isacharbar}{\kern0pt}{\isacharbraceright}{\kern0pt}\ {\isasymturnstile}\ \isaconst{gO{\isachardot}{\kern0pt}hfR{\isachardot}{\kern0pt}gz{\isacharunderscore}{\kern0pt}tr}\ \isavar{c}}%
}%
\SNIP{Hybrids-Paper-Statements:context:gzf-eval+1-0}{%
\isakeywordONE{context}\isamarkupfalse%
\ gzf{\isacharunderscore}{\kern0pt}eval%
}%
\SNIP{Hybrids-Paper-Statements:thm:gzf-sound+1-0}{%
\isakeywordONE{thm}\isamarkupfalse%
\ gzf{\isacharunderscore}{\kern0pt}sound%
\isanewline%
}%
\SNIP{Hybrids-Paper-Statements:thm:gzf-sound+1-1}{%
\isa{\isaconst{full{\isacharunderscore}{\kern0pt}zf{\isacharunderscore}{\kern0pt}model}\ \isavar{mem}\ \isavar{memp}\ \isavar{mpair}\ \isavar{muni}\ \isavar{mpow}\ \isavar{mrep}\ \isavar{msep}\ \isavar{mch}\ \isavar{momg}\ {\isasymLongrightarrow}\ {\isasymnot}\ \isaconst{gzf{\isacharunderscore}{\kern0pt}ent}\ \isavar{gp}\ {\isacharbraceleft}{\kern0pt}{\isacharbar}{\kern0pt}{\isacharbar}{\kern0pt}{\isacharbraceright}{\kern0pt}\ {\isacharparenleft}{\kern0pt}\isactrlbold {\isadigit{0}}\ \isactrlbold {\isacharequal}{\kern0pt}\ \isactrlbold {\isadigit{1}}{\isacharparenright}{\kern0pt}}%
}%
\SNIP{Hybrids-Paper-Statements:thm:gzf-arith-true+1-0}{%
\isakeywordONE{thm}\isamarkupfalse%
\ gzf{\isacharunderscore}{\kern0pt}arith{\isacharunderscore}{\kern0pt}true%
\isanewline%
}%
\SNIP{Hybrids-Paper-Statements:thm:gzf-arith-true+1-1}{%
\isa{{\isasymlbrakk}\isaconst{full{\isacharunderscore}{\kern0pt}zf{\isacharunderscore}{\kern0pt}model}\ \isavar{mem}\ \isavar{memp}\ \isavar{mpair}\ \isavar{muni}\ \isavar{mpow}\ \isavar{mrep}\ \isavar{msep}\ \isavar{mch}\ \isavar{momg}{\isacharsemicolon}{\kern0pt}\ \isaconst{gzf{\isacharunderscore}{\kern0pt}ent}\ \isavar{gp}\ {\isacharbraceleft}{\kern0pt}{\isacharbar}{\kern0pt}{\isacharbar}{\kern0pt}{\isacharbraceright}{\kern0pt}\ \isavar{c}{\isacharsemicolon}{\kern0pt}\ \isaconst{wft}\ \isavar{c}{\isacharsemicolon}{\kern0pt}\ \isaconst{Syntax{\isacharunderscore}{\kern0pt}Term{\isachardot}{\kern0pt}closed}\ \isavar{c}{\isasymrbrakk}\ {\isasymLongrightarrow}\ \isaconst{omv}\ \isavar{c}\ {\isasymlbrace}\isaconst{True}{\isasymrbrace}}%
}%
\SNIP{Hybrids-Paper-Statements:thm:gz-wmodel-of+1-0}{%
\isakeywordONE{thm}\isamarkupfalse%
\ gz{\isacharunderscore}{\kern0pt}wmodel{\isacharunderscore}{\kern0pt}of%
\isanewline%
}%
\SNIP{Hybrids-Paper-Statements:thm:gz-wmodel-of+1-1}{%
\isa{\isaconst{full{\isacharunderscore}{\kern0pt}zf{\isacharunderscore}{\kern0pt}model}\ \isavar{mem}\ \isavar{memp}\ \isavar{mpair}\ \isavar{muni}\ \isavar{mpow}\ \isavar{mrep}\ \isavar{msep}\ \isavar{mch}\ \isavar{momg}\ {\isasymLongrightarrow}\ \isaconst{gz{\isacharunderscore}{\kern0pt}wmodel}\ \isavar{mem}\ \isavar{memp}\ \isavar{mpair}\ \isavar{muni}\ \isavar{mpow}\ \isavar{mrep}\ \isavar{msep}\ \isavar{momg}\ \isavar{mch}}%
}%
\SNIP{Hybrids-Paper-Statements:thm:gzcm-inst1+1-0}{%
\isakeywordONE{thm}\isamarkupfalse%
\ gzcm{\isacharunderscore}{\kern0pt}inst{\isadigit{1}}%
\isanewline%
}%
\SNIP{Hybrids-Paper-Statements:thm:gzcm-inst1+1-1}{%
\isa{\isaconst{full{\isacharunderscore}{\kern0pt}zf{\isacharunderscore}{\kern0pt}model}\ \isavar{mem}\ \isavar{memp}\ \isavar{mpair}\ \isavar{muni}\ \isavar{mpow}\ \isavar{mrep}\ \isavar{msep}\ \isavar{mch}\ \isavar{momg}\ {\isasymLongrightarrow}\ \isaconst{gzcm{\isacharunderscore}{\kern0pt}model{\isadigit{1}}}\ \isavar{mem}\ \isavar{memp}\ \isavar{mpair}\ \isavar{muni}\ \isavar{mpow}\ \isavar{mrep}\ \isavar{msep}\ \isavar{momg}\ \isavar{mch}\ {\isacharparenleft}{\kern0pt}\isaconst{gzf{\isacharunderscore}{\kern0pt}eval{\isachardot}{\kern0pt}gzh}\ \isavar{mem}\ \isavar{memp}\ \isavar{mpair}\ \isavar{muni}\ \isavar{mpow}\ \isavar{mrep}\ \isavar{msep}\ \isavar{momg}\ \isavar{mch}{\isacharparenright}{\kern0pt}\ {\isacharparenleft}{\kern0pt}\isaconst{gzf{\isacharunderscore}{\kern0pt}eval{\isachardot}{\kern0pt}gzv}\ \isavar{mem}\ \isavar{memp}\ \isavar{mpair}\ \isavar{muni}\ \isavar{mpow}\ \isavar{mrep}\ \isavar{msep}\ \isavar{momg}\ \isavar{mch}{\isacharparenright}{\kern0pt}\ {\isacharparenleft}{\kern0pt}\isaconst{gzcmS}\ \isavar{mem}\ {\isacharparenleft}{\kern0pt}\isaconst{gzf{\isacharunderscore}{\kern0pt}eval{\isachardot}{\kern0pt}gzv}\ \isavar{mem}\ \isavar{memp}\ \isavar{mpair}\ \isavar{muni}\ \isavar{mpow}\ \isavar{mrep}\ \isavar{msep}\ \isavar{momg}\ \isavar{mch}{\isacharparenright}{\kern0pt}{\isacharparenright}{\kern0pt}\ {\isacharparenleft}{\kern0pt}\isaconst{gzcmR}\ \isavar{mem}\ {\isacharparenleft}{\kern0pt}\isaconst{gzf{\isacharunderscore}{\kern0pt}eval{\isachardot}{\kern0pt}gzv}\ \isavar{mem}\ \isavar{memp}\ \isavar{mpair}\ \isavar{muni}\ \isavar{mpow}\ \isavar{mrep}\ \isavar{msep}\ \isavar{momg}\ \isavar{mch}{\isacharparenright}{\kern0pt}{\isacharparenright}{\kern0pt}\ {\isacharparenleft}{\kern0pt}\isaconst{gz{\isacharunderscore}{\kern0pt}fp{\isachardot}{\kern0pt}gzcmMotE}\ {\isacharparenleft}{\kern0pt}\isaconst{gzf{\isacharunderscore}{\kern0pt}eval{\isachardot}{\kern0pt}gzh}\ \isavar{mem}\ \isavar{memp}\ \isavar{mpair}\ \isavar{muni}\ \isavar{mpow}\ \isavar{mrep}\ \isavar{msep}\ \isavar{momg}\ \isavar{mch}{\isacharparenright}{\kern0pt}\ {\isacharparenleft}{\kern0pt}\isaconst{gzf{\isacharunderscore}{\kern0pt}eval{\isachardot}{\kern0pt}gzv}\ \isavar{mem}\ \isavar{memp}\ \isavar{mpair}\ \isavar{muni}\ \isavar{mpow}\ \isavar{mrep}\ \isavar{msep}\ \isavar{momg}\ \isavar{mch}{\isacharparenright}{\kern0pt}{\isacharparenright}{\kern0pt}}%
}%
\SNIP{Hybrids-Paper-Statements:context:gz-fpmodel+1-0}{%
\isakeywordONE{context}\isamarkupfalse%
\ gz{\isacharunderscore}{\kern0pt}fpmodel%
}%
\SNIP{Hybrids-Paper-Statements:thm:gzf-sound-A+1-0}{%
\isakeywordONE{thm}\isamarkupfalse%
\ gzf{\isacharunderscore}{\kern0pt}sound{\isacharunderscore}{\kern0pt}A%
\isanewline%
}%
\SNIP{Hybrids-Paper-Statements:thm:gzf-sound-A+1-1}{%
\isa{\isaconst{gz{\isacharunderscore}{\kern0pt}fpmodel}\ \isavar{mem}\ \isavar{memp}\ \isavar{mpair}\ \isavar{muni}\ \isavar{mpow}\ \isavar{mrep}\ \isavar{msep}\ \isavar{momg}\ \isavar{mch}\ \isavar{gzh}\ \isavar{gzv}\ {\isasymLongrightarrow}\ {\isasymnot}\ \isaconst{gzf{\isacharunderscore}{\kern0pt}ent}\ \isavar{gp}\ {\isacharbraceleft}{\kern0pt}{\isacharbar}{\kern0pt}{\isacharbar}{\kern0pt}{\isacharbraceright}{\kern0pt}\ {\isacharparenleft}{\kern0pt}\isactrlbold {\isadigit{0}}\ \isactrlbold {\isacharequal}{\kern0pt}\ \isactrlbold {\isadigit{1}}{\isacharparenright}{\kern0pt}}%
}%
\SNIP{Hybrids-Paper-Statements:context:gzcm-model2+1-0}{%
\isakeywordONE{context}\isamarkupfalse%
\ gzcm{\isacharunderscore}{\kern0pt}model{\isadigit{2}}%
}%
\SNIP{Hybrids-Paper-Statements:thm:gzcm-fpmodel+1-0}{%
\isakeywordONE{thm}\isamarkupfalse%
\ gzcm{\isacharunderscore}{\kern0pt}fpmodel%
\isanewline%
}%
\SNIP{Hybrids-Paper-Statements:thm:gzcm-fpmodel+1-1}{%
\isa{\isaconst{gzcm{\isacharunderscore}{\kern0pt}model{\isadigit{2}}}\ \isavar{mem}\ \isavar{memp}\ \isavar{mpair}\ \isavar{muni}\ \isavar{mpow}\ \isavar{mrep}\ \isavar{msep}\ \isavar{momg}\ \isavar{mch}\ \isavar{gzh}\ \isavar{gzv}\ \isavar{ClsS}\ \isavar{ClsR}\ {\isasymLongrightarrow}\ \isaconst{gz{\isacharunderscore}{\kern0pt}fpmodel}\ \isavar{mem}\ \isavar{memp}\ \isavar{mpair}\ \isavar{muni}\ \isavar{mpow}\ \isavar{mrep}\ \isavar{msep}\ \isavar{momg}\ \isavar{mch}\ \isavar{gzh}\ \isavar{gzv}}%
}%
\SNIP{Hybrids-Paper-Statements:thm:gzcm-sound2+1-0}{%
\isakeywordONE{thm}\isamarkupfalse%
\ gzcm{\isacharunderscore}{\kern0pt}sound{\isadigit{2}}%
\isanewline%
}%
\SNIP{Hybrids-Paper-Statements:thm:gzcm-sound2+1-1}{%
\isa{\isaconst{gzcm{\isacharunderscore}{\kern0pt}model{\isadigit{2}}}\ \isavar{mem}\ \isavar{memp}\ \isavar{mpair}\ \isavar{muni}\ \isavar{mpow}\ \isavar{mrep}\ \isavar{msep}\ \isavar{momg}\ \isavar{mch}\ \isavar{gzh}\ \isavar{gzv}\ \isavar{ClsS}\ \isavar{ClsR}\ {\isasymLongrightarrow}\ {\isasymnot}\ \isaconst{gzf{\isacharunderscore}{\kern0pt}ent}\ \isavar{gp}\ {\isacharbraceleft}{\kern0pt}{\isacharbar}{\kern0pt}{\isacharbar}{\kern0pt}{\isacharbraceright}{\kern0pt}\ {\isacharparenleft}{\kern0pt}\isactrlbold {\isadigit{0}}\ \isactrlbold {\isacharequal}{\kern0pt}\ \isactrlbold {\isadigit{1}}{\isacharparenright}{\kern0pt}}%
}%
\SNIP{Hybrids-Paper-Statements:context:gzcm-model1+1-0}{%
\isakeywordONE{context}\isamarkupfalse%
\ gzcm{\isacharunderscore}{\kern0pt}model{\isadigit{1}}%
}%
\SNIP{Hybrids-Paper-Statements:thm:gzcm-tier2+1-0}{%
\isakeywordONE{thm}\isamarkupfalse%
\ gzcm{\isacharunderscore}{\kern0pt}tier{\isadigit{2}}%
\isanewline%
}%
\SNIP{Hybrids-Paper-Statements:thm:gzcm-tier2+1-1}{%
\isa{\isaconst{gzcm{\isacharunderscore}{\kern0pt}model{\isadigit{1}}}\ \isavar{mem}\ \isavar{memp}\ \isavar{mpair}\ \isavar{muni}\ \isavar{mpow}\ \isavar{mrep}\ \isavar{msep}\ \isavar{momg}\ \isavar{mch}\ \isavar{gzh}\ \isavar{gzv}\ \isavar{ClsS}\ \isavar{ClsR}\ \isavar{ClsE}\ {\isasymLongrightarrow}\ \isaconst{gzcm{\isacharunderscore}{\kern0pt}model{\isadigit{2}}}\ \isavar{mem}\ \isavar{memp}\ \isavar{mpair}\ \isavar{muni}\ \isavar{mpow}\ \isavar{mrep}\ \isavar{msep}\ \isavar{momg}\ \isavar{mch}\ \isavar{gzh}\ \isavar{gzv}\ \isavar{ClsS}\ \isavar{ClsR}}%
}%
\SNIP{Hybrids-Paper-Statements:context:sat-gzf+1-0}{%
\isakeywordONE{context}\isamarkupfalse%
\ sat{\isacharunderscore}{\kern0pt}gzf%
}%
\SNIP{Hybrids-Paper-Statements:thm:sat-tarski+1-0}{%
\isakeywordONE{thm}\isamarkupfalse%
\ sat{\isacharunderscore}{\kern0pt}tarski%
\isanewline%
}%
\SNIP{Hybrids-Paper-Statements:thm:sat-tarski+1-1}{%
\isa{{\isasymlbrakk}\isaconst{zf{\isacharunderscore}{\kern0pt}syntax{\isachardot}{\kern0pt}zz{\isacharunderscore}{\kern0pt}zwf}\ {\isasymlbrace}\isaconst{roNot}{\isasymrbrace}\ {\isasymlbrace}\isaconst{roOr}{\isasymrbrace}\ {\isasymlbrace}\isaconst{roEq}{\isasymrbrace}\ {\isadigit{1}}{\isadigit{0}}\ {\isadigit{1}}{\isadigit{1}}\ \isavar{{\isasymphi}}{\isacharsemicolon}{\kern0pt}\ \isaconst{fresh}\ {\isacharparenleft}{\kern0pt}\isaconst{length}\ \isavar{ts}{\isacharparenright}{\kern0pt}\ \isavar{{\isasymphi}}{\isacharsemicolon}{\kern0pt}\ \isaconst{wfcW}\ {\isacharparenleft}{\kern0pt}\isaconst{sgk{\isachardot}{\kern0pt}wftx}\ \isaconst{gzE}{\isacharparenright}{\kern0pt}\ \isavar{{\isasymGamma}}{\isacharsemicolon}{\kern0pt}\ \isaconst{sgk{\isachardot}{\kern0pt}gzf{\isacharunderscore}{\kern0pt}ent}\ \isavar{gp}\ \isavar{{\isasymGamma}}\ {\isacharparenleft}{\kern0pt}\isaconst{sgk{\isachardot}{\kern0pt}gzS}\ \isavar{e}{\isacharparenright}{\kern0pt}{\isacharsemicolon}{\kern0pt}\ {\isasymAnd}\isabound{i}{\isachardot}{\kern0pt}\ \isabound{i}\ {\isacharless}{\kern0pt}\ \isaconst{length}\ \isavar{ts}\ {\isasymLongrightarrow}\ \isaconst{sgk{\isachardot}{\kern0pt}gzf{\isacharunderscore}{\kern0pt}ent}\ \isavar{gp}\ \isavar{{\isasymGamma}}\ {\isacharparenleft}{\kern0pt}\isaconst{sgk{\isachardot}{\kern0pt}gzEq}\ {\isacharparenleft}{\kern0pt}\isaconst{sgk{\isachardot}{\kern0pt}kfe{\isachardot}{\kern0pt}prj}\ {\isacharparenleft}{\kern0pt}\isaconst{sgk{\isachardot}{\kern0pt}trm{\isacharunderscore}{\kern0pt}num}\ \isabound{i}{\isacharparenright}{\kern0pt}\ \isavar{e}{\isacharparenright}{\kern0pt}\ {\isacharparenleft}{\kern0pt}\isavar{ts}\ {\isacharbang}{\kern0pt}\ \isabound{i}{\isacharparenright}{\kern0pt}{\isacharparenright}{\kern0pt}{\isasymrbrakk}\ {\isasymLongrightarrow}\ \isaconst{gcalc{\isacharunderscore}{\kern0pt}sig{\isachardot}{\kern0pt}zsx{\isacharunderscore}{\kern0pt}bic}\ {\isacharparenleft}{\kern0pt}\isaconst{sgk{\isachardot}{\kern0pt}gzf{\isacharunderscore}{\kern0pt}ent}\ \isavar{gp}{\isacharparenright}{\kern0pt}\ \isavar{{\isasymGamma}}\ {\isacharparenleft}{\kern0pt}\isaconst{sgk{\isachardot}{\kern0pt}kst{\isachardot}{\kern0pt}zsx{\isacharunderscore}{\kern0pt}Sat}\ {\isacharparenleft}{\kern0pt}\isaconst{sgk{\isachardot}{\kern0pt}trm{\isacharunderscore}{\kern0pt}num}\ {\isasymlbrace}\isavar{{\isasymphi}}{\isasymrbrace}{\isacharparenright}{\kern0pt}\ \isavar{e}{\isacharparenright}{\kern0pt}\ {\isacharparenleft}{\kern0pt}\isaconst{gzms}\ \isavar{ts}\ {\isasymdownharpoonleft}\ \isaconst{sgk{\isachardot}{\kern0pt}gz{\isacharunderscore}{\kern0pt}tr}\ \isavar{{\isasymphi}}{\isacharparenright}{\kern0pt}}%
}%
\SNIP{Hybrids-Paper-Statements:context:sat-gzf-tot+1-0}{%
\isakeywordONE{context}\isamarkupfalse%
\ sat{\isacharunderscore}{\kern0pt}gzf{\isacharunderscore}{\kern0pt}tot%
}%
\SNIP{Hybrids-Paper-Statements:thm:sat-TOT+1-0}{%
\isakeywordONE{thm}\isamarkupfalse%
\ sat{\isacharunderscore}{\kern0pt}TOT%
\isanewline%
}%
\SNIP{Hybrids-Paper-Statements:thm:sat-TOT+1-1}{%
\isa{{\isasymlbrakk}\isaconst{sat{\isacharunderscore}{\kern0pt}gzf{\isacharunderscore}{\kern0pt}tot}\ \isavar{gp}{\isacharsemicolon}{\kern0pt}\ \isaconst{wfcW}\ {\isacharparenleft}{\kern0pt}\isaconst{sgk{\isachardot}{\kern0pt}wftx}\ \isaconst{gzE}{\isacharparenright}{\kern0pt}\ \isavar{{\isasymGamma}}{\isacharsemicolon}{\kern0pt}\ \isaconst{sgk{\isachardot}{\kern0pt}gzf{\isacharunderscore}{\kern0pt}ent}\ \isavar{gp}\ \isavar{{\isasymGamma}}\ {\isacharparenleft}{\kern0pt}\isaconst{sgk{\isachardot}{\kern0pt}trmNat}\ \isavar{c}{\isacharparenright}{\kern0pt}{\isacharsemicolon}{\kern0pt}\ \isaconst{sgk{\isachardot}{\kern0pt}wft}\ \isavar{c}{\isacharsemicolon}{\kern0pt}\ \isaconst{sgk{\isachardot}{\kern0pt}gzf{\isacharunderscore}{\kern0pt}ent}\ \isavar{gp}\ \isavar{{\isasymGamma}}\ {\isacharparenleft}{\kern0pt}\isaconst{sgk{\isachardot}{\kern0pt}gzS}\ \isavar{e}{\isacharparenright}{\kern0pt}{\isasymrbrakk}\ {\isasymLongrightarrow}\ \isaconst{sgk{\isachardot}{\kern0pt}gzf{\isacharunderscore}{\kern0pt}ent}\ \isavar{gp}\ \isavar{{\isasymGamma}}\ {\isacharparenleft}{\kern0pt}\isaconst{sgk{\isachardot}{\kern0pt}trmTypeBool}\ {\isacharparenleft}{\kern0pt}\isaconst{sgk{\isachardot}{\kern0pt}kst{\isachardot}{\kern0pt}zsx{\isacharunderscore}{\kern0pt}Sat}\ \isavar{c}\ \isavar{e}{\isacharparenright}{\kern0pt}{\isacharparenright}{\kern0pt}}%
}%
\SNIP{Hybrids-Paper-Statements:thm:zsx-ax-In-at+1-0}{%
\isakeywordONE{thm}\isamarkupfalse%
\ zsx{\isacharunderscore}{\kern0pt}ax{\isacharunderscore}{\kern0pt}In{\isacharunderscore}{\kern0pt}at%
\isanewline%
}%
\SNIP{Hybrids-Paper-Statements:thm:zsx-ax-In-at+1-1}{%
\isa{\isaconst{sat{\isacharunderscore}{\kern0pt}gzf{\isacharunderscore}{\kern0pt}tot}\ \isavar{gp}\ {\isasymLongrightarrow}\ \isaconst{sgk{\isachardot}{\kern0pt}gzf{\isacharunderscore}{\kern0pt}ent}\ \isavar{gp}\ {\isasymemptyset}\ \isaconst{sgk{\isachardot}{\kern0pt}satx{\isacharunderscore}{\kern0pt}axIn}}%
}%
\SNIP{Hybrids-Paper-Statements:thm:zsx-ax-Eq-at+1-0}{%
\isakeywordONE{thm}\isamarkupfalse%
\ zsx{\isacharunderscore}{\kern0pt}ax{\isacharunderscore}{\kern0pt}Eq{\isacharunderscore}{\kern0pt}at%
\isanewline%
}%
\SNIP{Hybrids-Paper-Statements:thm:zsx-ax-Eq-at+1-1}{%
\isa{\isaconst{sat{\isacharunderscore}{\kern0pt}gzf{\isacharunderscore}{\kern0pt}tot}\ \isavar{gp}\ {\isasymLongrightarrow}\ \isaconst{sgk{\isachardot}{\kern0pt}gzf{\isacharunderscore}{\kern0pt}ent}\ \isavar{gp}\ {\isasymemptyset}\ \isaconst{sgk{\isachardot}{\kern0pt}satx{\isacharunderscore}{\kern0pt}axEq}}%
}%
\SNIP{Hybrids-Paper-Statements:thm:zsx-ax-Neg-at+1-0}{%
\isakeywordONE{thm}\isamarkupfalse%
\ zsx{\isacharunderscore}{\kern0pt}ax{\isacharunderscore}{\kern0pt}Neg{\isacharunderscore}{\kern0pt}at%
\isanewline%
}%
\SNIP{Hybrids-Paper-Statements:thm:zsx-ax-Neg-at+1-1}{%
\isa{\isaconst{sat{\isacharunderscore}{\kern0pt}gzf{\isacharunderscore}{\kern0pt}tot}\ \isavar{gp}\ {\isasymLongrightarrow}\ \isaconst{sgk{\isachardot}{\kern0pt}gzf{\isacharunderscore}{\kern0pt}ent}\ \isavar{gp}\ {\isasymemptyset}\ \isaconst{sgk{\isachardot}{\kern0pt}kst{\isachardot}{\kern0pt}satx{\isacharunderscore}{\kern0pt}axNeg}}%
}%
\SNIP{Hybrids-Paper-Statements:thm:zsx-ax-Or-at+1-0}{%
\isakeywordONE{thm}\isamarkupfalse%
\ zsx{\isacharunderscore}{\kern0pt}ax{\isacharunderscore}{\kern0pt}Or{\isacharunderscore}{\kern0pt}at%
\isanewline%
}%
\SNIP{Hybrids-Paper-Statements:thm:zsx-ax-Or-at+1-1}{%
\isa{\isaconst{sat{\isacharunderscore}{\kern0pt}gzf{\isacharunderscore}{\kern0pt}tot}\ \isavar{gp}\ {\isasymLongrightarrow}\ \isaconst{sgk{\isachardot}{\kern0pt}gzf{\isacharunderscore}{\kern0pt}ent}\ \isavar{gp}\ {\isasymemptyset}\ \isaconst{sgk{\isachardot}{\kern0pt}kst{\isachardot}{\kern0pt}satx{\isacharunderscore}{\kern0pt}axOr}}%
}%
\SNIP{Hybrids-Paper-Statements:thm:zsx-ax-All-at+1-0}{%
\isakeywordONE{thm}\isamarkupfalse%
\ zsx{\isacharunderscore}{\kern0pt}ax{\isacharunderscore}{\kern0pt}All{\isacharunderscore}{\kern0pt}at%
\isanewline%
}%
\SNIP{Hybrids-Paper-Statements:thm:zsx-ax-All-at+1-1}{%
\isa{\isaconst{sat{\isacharunderscore}{\kern0pt}gzf{\isacharunderscore}{\kern0pt}tot}\ \isavar{gp}\ {\isasymLongrightarrow}\ \isaconst{sgk{\isachardot}{\kern0pt}gzf{\isacharunderscore}{\kern0pt}ent}\ \isavar{gp}\ {\isasymemptyset}\ \isaconst{sgk{\isachardot}{\kern0pt}kst{\isachardot}{\kern0pt}satx{\isacharunderscore}{\kern0pt}axAll}}%
}%
\SNIP{Hybrids-Paper-Statements:thm:zsx-ax-Tarski-at+1-0}{%
\isakeywordONE{thm}\isamarkupfalse%
\ zsx{\isacharunderscore}{\kern0pt}ax{\isacharunderscore}{\kern0pt}Tarski{\isacharunderscore}{\kern0pt}at%
\isanewline%
}%
\SNIP{Hybrids-Paper-Statements:thm:zsx-ax-Tarski-at+1-1}{%
\isa{\isaconst{sat{\isacharunderscore}{\kern0pt}gzf{\isacharunderscore}{\kern0pt}tot}\ \isavar{gp}\ {\isasymLongrightarrow}\ \isaconst{sgk{\isachardot}{\kern0pt}gzf{\isacharunderscore}{\kern0pt}ent}\ \isavar{gp}\ {\isasymemptyset}\ \isaconst{sgk{\isachardot}{\kern0pt}satx{\isacharunderscore}{\kern0pt}axTarski}}%
}%
\SNIP{Hybrids-Paper-Statements:context:gmk-host+1-0}{%
\isakeywordONE{context}\isamarkupfalse%
\ gmk{\isacharunderscore}{\kern0pt}host%
}%
\SNIP{Hybrids-Paper-Statements:thm:adm-sub+1-0}{%
\isakeywordONE{thm}\isamarkupfalse%
\ adm{\isacharunderscore}{\kern0pt}sub%
\isanewline%
}%
\SNIP{Hybrids-Paper-Statements:thm:adm-sub+1-1}{%
\isa{\isaconst{gmk{\isacharunderscore}{\kern0pt}host}\ \isavar{ent}\ \isavar{adm}\ {\isasymLongrightarrow}\ \isavar{adm}\ {\isacharparenleft}{\kern0pt}\isaconst{gms{\isacharunderscore}{\kern0pt}subT}\ \isavar{{\isasymsigma}}\ \isavar{X}{\isacharparenright}{\kern0pt}\ {\isacharequal}{\kern0pt}\ \isavar{adm}\ \isavar{X}}%
}%
\SNIP{Hybrids-Paper-Statements:thm:adm-dec+1-0}{%
\isakeywordONE{thm}\isamarkupfalse%
\ adm{\isacharunderscore}{\kern0pt}dec%
\isanewline%
}%
\SNIP{Hybrids-Paper-Statements:thm:adm-dec+1-1}{%
\isa{{\isasymlbrakk}\isaconst{gmk{\isacharunderscore}{\kern0pt}host}\ \isavar{ent}\ \isavar{adm}{\isacharsemicolon}{\kern0pt}\ \isavar{adm}\ \isavar{X}{\isacharsemicolon}{\kern0pt}\ \isaconst{wfc}\ \isavar{{\isasymGamma}}{\isacharsemicolon}{\kern0pt}\ {\isasymforall}\isabound{e}{\isasymin}\isaconst{set}\ \isavar{{\isasymrho}}{\isachardot}{\kern0pt}\ \isavar{ent}\ \isavar{{\isasymGamma}}\ {\isacharparenleft}{\kern0pt}\isabound{e}\ \isactrlbold N{\isacharparenright}{\kern0pt}{\isacharsemicolon}{\kern0pt}\ \isavar{ent}\ \isavar{{\isasymGamma}}\ {\isacharparenleft}{\kern0pt}\isavar{x}\ \isactrlbold N{\isacharparenright}{\kern0pt}{\isacharsemicolon}{\kern0pt}\ \isavar{ent}\ \isavar{{\isasymGamma}}\ {\isacharparenleft}{\kern0pt}\isavar{x{\isacharprime}{\kern0pt}}\ \isactrlbold N{\isacharparenright}{\kern0pt}{\isacharsemicolon}{\kern0pt}\ \isavar{ent}\ \isavar{{\isasymGamma}}\ {\isacharparenleft}{\kern0pt}\isavar{w}\ \isactrlbold N{\isacharparenright}{\kern0pt}{\isasymrbrakk}\ {\isasymLongrightarrow}\ \isavar{ent}\ \isavar{{\isasymGamma}}\ {\isacharparenleft}{\kern0pt}\isaconst{gmk{\isacharunderscore}{\kern0pt}hyp}\ \isavar{X}\ \isavar{{\isasymtau}}\ \isavar{{\isasymrho}}\ \isavar{x}\ \isavar{x{\isacharprime}{\kern0pt}}\ \isavar{w}\ \isactrlbold B{\isacharparenright}{\kern0pt}}%
}%
\SNIP{Hybrids-Paper-Statements:context:gma-host+1-0}{%
\isakeywordONE{context}\isamarkupfalse%
\ gma{\isacharunderscore}{\kern0pt}host%
}%
\SNIP{Hybrids-Paper-Statements:thm:gma-per-B+1-0}{%
\isakeywordONE{thm}\isamarkupfalse%
\ gma{\isacharunderscore}{\kern0pt}per{\isacharunderscore}{\kern0pt}B%
\isanewline%
}%
\SNIP{Hybrids-Paper-Statements:thm:gma-per-B+1-1}{%
\isa{{\isasymlbrakk}\isaconst{gma{\isacharunderscore}{\kern0pt}host}\ \isavar{ent}{\isacharsemicolon}{\kern0pt}\ \isaconst{gcalc{\isacharunderscore}{\kern0pt}strip{\isachardot}{\kern0pt}gmk{\isacharunderscore}{\kern0pt}envN}\ \isavar{ent}\ \isavar{{\isasymGamma}}\ \isavar{{\isasymrho}}{\isacharsemicolon}{\kern0pt}\ \isavar{ent}\ \isavar{{\isasymGamma}}\ {\isacharparenleft}{\kern0pt}\isavar{z}\ \isactrlbold N{\isacharparenright}{\kern0pt}{\isacharsemicolon}{\kern0pt}\ \isavar{ent}\ \isavar{{\isasymGamma}}\ {\isacharparenleft}{\kern0pt}\isavar{z{\isacharprime}{\kern0pt}}\ \isactrlbold N{\isacharparenright}{\kern0pt}{\isasymrbrakk}\ {\isasymLongrightarrow}\ \isavar{ent}\ \isavar{{\isasymGamma}}\ {\isacharparenleft}{\kern0pt}\isaconst{gmk{\isacharunderscore}{\kern0pt}per}\ \isavar{X}\ \isavar{{\isasymtau}}\ \isavar{{\isasymrho}}\ \isavar{z}\ \isavar{z{\isacharprime}{\kern0pt}}\ \isactrlbold B{\isacharparenright}{\kern0pt}}%
}%
\SNIP{Hybrids-Paper-Statements:thm:gma-host-top+1-0}{%
\isakeywordONE{thm}\isamarkupfalse%
\ gma{\isacharunderscore}{\kern0pt}host{\isacharunderscore}{\kern0pt}top%
\isanewline%
}%
\SNIP{Hybrids-Paper-Statements:thm:gma-host-top+1-1}{%
\isa{\isaconst{gma{\isacharunderscore}{\kern0pt}host}\ \isavar{ent}\ {\isasymLongrightarrow}\ \isaconst{gmk{\isacharunderscore}{\kern0pt}host}\ \isavar{ent}\ {\isacharparenleft}{\kern0pt}{\isasymlambda}{\isacharunderscore}{\kern0pt}{\isachardot}{\kern0pt}\ \isaconst{True}{\isacharparenright}{\kern0pt}}%
}%
\SNIP{Hybrids-Paper-Statements:thm:gma-soundT+1-0}{%
\isakeywordONE{thm}\isamarkupfalse%
\ gma{\isacharunderscore}{\kern0pt}soundT%
\isanewline%
}%
\SNIP{Hybrids-Paper-Statements:thm:gma-soundT+1-1}{%
\isa{{\isasymlbrakk}\isaconst{gma{\isacharunderscore}{\kern0pt}host}\ \isavar{ent}{\isacharsemicolon}{\kern0pt}\ \isaconst{gml{\isacharunderscore}{\kern0pt}der}\ \isavar{J}{\isacharsemicolon}{\kern0pt}\ \isaconst{gms{\isacharunderscore}{\kern0pt}gml{\isacharunderscore}{\kern0pt}vctx}\ {\isacharparenleft}{\kern0pt}\isaconst{gms{\isacharunderscore}{\kern0pt}gml{\isacharunderscore}{\kern0pt}ctx}\ \isavar{J}{\isacharparenright}{\kern0pt}{\isasymrbrakk}\ {\isasymLongrightarrow}\ \isaconst{gmk{\isacharunderscore}{\kern0pt}host{\isachardot}{\kern0pt}gmk{\isacharunderscore}{\kern0pt}holds}\ \isavar{ent}\ {\isacharparenleft}{\kern0pt}{\isasymlambda}{\isacharunderscore}{\kern0pt}{\isachardot}{\kern0pt}\ \isaconst{True}{\isacharparenright}{\kern0pt}\ \isavar{J}}%
}%
\SNIP{Hybrids-Paper-Statements:thm:gma-total-N+1-0}{%
\isakeywordONE{thm}\isamarkupfalse%
\ gma{\isacharunderscore}{\kern0pt}total{\isacharunderscore}{\kern0pt}N%
\isanewline%
}%
\SNIP{Hybrids-Paper-Statements:thm:gma-total-N+1-1}{%
\isa{{\isasymlbrakk}\isaconst{gma{\isacharunderscore}{\kern0pt}host}\ \isavar{ent}{\isacharsemicolon}{\kern0pt}\ \isaconst{gml{\isacharunderscore}{\kern0pt}der}\ {\isacharparenleft}{\kern0pt}\isaconst{JEl}\ {\isacharbrackleft}{\kern0pt}{\isacharbrackright}{\kern0pt}\ \isavar{c}\ \isaconst{gmlNat}{\isacharparenright}{\kern0pt}{\isasymrbrakk}\ {\isasymLongrightarrow}\ \isavar{ent}\ {\isasymemptyset}\ {\isacharparenleft}{\kern0pt}\isaconst{rga{\isachardot}{\kern0pt}dper}\ \isaconst{DN}\ {\isacharparenleft}{\kern0pt}\isaconst{rga{\isachardot}{\kern0pt}gmkC}\ {\isacharparenleft}{\kern0pt}\isaconst{gms{\isacharunderscore}{\kern0pt}erO}\ \isavar{c}{\isacharparenright}{\kern0pt}\ {\isacharbrackleft}{\kern0pt}{\isacharbrackright}{\kern0pt}{\isacharparenright}{\kern0pt}\ {\isacharparenleft}{\kern0pt}\isaconst{rga{\isachardot}{\kern0pt}gmkC}\ {\isacharparenleft}{\kern0pt}\isaconst{gms{\isacharunderscore}{\kern0pt}erO}\ \isavar{c}{\isacharparenright}{\kern0pt}\ {\isacharbrackleft}{\kern0pt}{\isacharbrackright}{\kern0pt}{\isacharparenright}{\kern0pt}{\isacharparenright}{\kern0pt}}%
}%
\SNIP{Hybrids-Paper-Statements:context:gma-omhost+1-0}{%
\isakeywordONE{context}\isamarkupfalse%
\ gma{\isacharunderscore}{\kern0pt}omhost%
}%
\SNIP{Hybrids-Paper-Statements:thm:gma-om+1-0}{%
\isakeywordONE{thm}\isamarkupfalse%
\ gma{\isacharunderscore}{\kern0pt}om%
\isanewline%
}%
\SNIP{Hybrids-Paper-Statements:thm:gma-om+1-1}{%
\isa{{\isasymlbrakk}\isaconst{gma{\isacharunderscore}{\kern0pt}omhost}\ \isavar{ent}{\isacharsemicolon}{\kern0pt}\ \isavar{ent}\ {\isasymemptyset}\ \isavar{c}{\isasymrbrakk}\ {\isasymLongrightarrow}\ \isaconst{rga{\isachardot}{\kern0pt}omv}\ \isavar{c}\ {\isasymlbrace}\isaconst{True}{\isasymrbrace}}%
}%
\SNIP{Hybrids-Paper-Statements:thm:gma-val-unique+1-0}{%
\isakeywordONE{thm}\isamarkupfalse%
\ gma{\isacharunderscore}{\kern0pt}val{\isacharunderscore}{\kern0pt}unique%
\isanewline%
}%
\SNIP{Hybrids-Paper-Statements:thm:gma-val-unique+1-1}{%
\isa{{\isasymlbrakk}\isaconst{gma{\isacharunderscore}{\kern0pt}omhost}\ \isavar{ent}{\isacharsemicolon}{\kern0pt}\ \isavar{ent}\ {\isasymemptyset}\ {\isacharparenleft}{\kern0pt}\isavar{c}\ \isactrlbold N{\isacharparenright}{\kern0pt}{\isacharsemicolon}{\kern0pt}\ \isavar{ent}\ {\isasymemptyset}\ {\isacharparenleft}{\kern0pt}\isaconst{rga{\isachardot}{\kern0pt}cmVal}\ \isavar{c}\ {\isacharparenleft}{\kern0pt}\isactrlbold n\isavar{a}{\isacharparenright}{\kern0pt}{\isacharparenright}{\kern0pt}{\isacharsemicolon}{\kern0pt}\ \isavar{ent}\ {\isasymemptyset}\ {\isacharparenleft}{\kern0pt}\isaconst{rga{\isachardot}{\kern0pt}cmVal}\ \isavar{c}\ {\isacharparenleft}{\kern0pt}\isactrlbold n\isavar{b}{\isacharparenright}{\kern0pt}{\isacharparenright}{\kern0pt}{\isasymrbrakk}\ {\isasymLongrightarrow}\ \isavar{a}\ {\isacharequal}{\kern0pt}\ \isavar{b}}%
}%
\SNIP{Hybrids-Paper-Statements:thm:gma-codeval-N+1-0}{%
\isakeywordONE{thm}\isamarkupfalse%
\ gma{\isacharunderscore}{\kern0pt}codeval{\isacharunderscore}{\kern0pt}N%
\isanewline%
}%
\SNIP{Hybrids-Paper-Statements:thm:gma-codeval-N+1-1}{%
\isa{{\isasymlbrakk}\isaconst{gma{\isacharunderscore}{\kern0pt}omhost}\ \isavar{ent}{\isacharsemicolon}{\kern0pt}\ \isaconst{gml{\isacharunderscore}{\kern0pt}der}\ {\isacharparenleft}{\kern0pt}\isaconst{JEl}\ {\isacharbrackleft}{\kern0pt}{\isacharbrackright}{\kern0pt}\ \isavar{c}\ \isaconst{gmlNat}{\isacharparenright}{\kern0pt}{\isasymrbrakk}\ {\isasymLongrightarrow}\ {\isasymexists}{\isacharbang}{\kern0pt}\isabound{n}{\isachardot}{\kern0pt}\ \isavar{ent}\ {\isasymemptyset}\ {\isacharparenleft}{\kern0pt}\isaconst{rga{\isachardot}{\kern0pt}cmVal}\ {\isacharparenleft}{\kern0pt}\isaconst{rga{\isachardot}{\kern0pt}gmkC}\ {\isacharparenleft}{\kern0pt}\isaconst{gms{\isacharunderscore}{\kern0pt}erO}\ \isavar{c}{\isacharparenright}{\kern0pt}\ {\isacharbrackleft}{\kern0pt}{\isacharbrackright}{\kern0pt}{\isacharparenright}{\kern0pt}\ {\isacharparenleft}{\kern0pt}\isactrlbold n\isabound{n}{\isacharparenright}{\kern0pt}{\isacharparenright}{\kern0pt}}%
}%
\SNIP{Hybrids-Paper-Statements:thm:gma-codeval-fun+1-0}{%
\isakeywordONE{thm}\isamarkupfalse%
\ gma{\isacharunderscore}{\kern0pt}codeval{\isacharunderscore}{\kern0pt}fun%
\isanewline%
}%
\SNIP{Hybrids-Paper-Statements:thm:gma-codeval-fun+1-1}{%
\isa{{\isasymlbrakk}\isaconst{gma{\isacharunderscore}{\kern0pt}omhost}\ \isavar{ent}{\isacharsemicolon}{\kern0pt}\ \isaconst{gml{\isacharunderscore}{\kern0pt}der}\ {\isacharparenleft}{\kern0pt}\isaconst{JEl}\ {\isacharbrackleft}{\kern0pt}{\isacharbrackright}{\kern0pt}\ \isavar{f}\ \isaconst{gpg{\isacharunderscore}{\kern0pt}ctl{\isacharunderscore}{\kern0pt}PiNN}{\isacharparenright}{\kern0pt}{\isasymrbrakk}\ {\isasymLongrightarrow}\ {\isasymexists}{\isacharbang}{\kern0pt}\isabound{n}{\isachardot}{\kern0pt}\ \isavar{ent}\ {\isasymemptyset}\ {\isacharparenleft}{\kern0pt}\isaconst{rga{\isachardot}{\kern0pt}cmVal}\ {\isacharparenleft}{\kern0pt}\isaconst{rga{\isachardot}{\kern0pt}cmApp}\ {\isacharparenleft}{\kern0pt}\isaconst{rga{\isachardot}{\kern0pt}gmkC}\ {\isacharparenleft}{\kern0pt}\isaconst{gms{\isacharunderscore}{\kern0pt}erO}\ \isavar{f}{\isacharparenright}{\kern0pt}\ {\isacharbrackleft}{\kern0pt}{\isacharbrackright}{\kern0pt}{\isacharparenright}{\kern0pt}\ {\isacharparenleft}{\kern0pt}\isaconst{rga{\isachardot}{\kern0pt}cmNum}\ {\isacharparenleft}{\kern0pt}\isactrlbold n\isavar{m}{\isacharparenright}{\kern0pt}{\isacharparenright}{\kern0pt}{\isacharparenright}{\kern0pt}\ {\isacharparenleft}{\kern0pt}\isactrlbold n\isabound{n}{\isacharparenright}{\kern0pt}{\isacharparenright}{\kern0pt}}%
}%
\SNIP{Hybrids-Paper-Statements:thm:gma-consistent+1-0}{%
\isakeywordONE{thm}\isamarkupfalse%
\ gma{\isacharunderscore}{\kern0pt}consistent%
\isanewline%
}%
\SNIP{Hybrids-Paper-Statements:thm:gma-consistent+1-1}{%
\isa{\isaconst{gma{\isacharunderscore}{\kern0pt}omhost}\ \isavar{ent}\ {\isasymLongrightarrow}\ {\isasymnot}\ \isaconst{gml{\isacharunderscore}{\kern0pt}der}\ {\isacharparenleft}{\kern0pt}\isaconst{JEl}\ {\isacharbrackleft}{\kern0pt}{\isacharbrackright}{\kern0pt}\ \isavar{c}\ {\isacharparenleft}{\kern0pt}\isaconst{gmlFin}\ {\isadigit{0}}{\isacharparenright}{\kern0pt}{\isacharparenright}{\kern0pt}\isasep\isanewline%
}%
\SNIP{Hybrids-Paper-Statements:thm:gma-consistent+1-2}{%
\isaconst{gma{\isacharunderscore}{\kern0pt}omhost}\ \isavar{ent}\ {\isasymLongrightarrow}\ {\isasymnot}\ \isaconst{gml{\isacharunderscore}{\kern0pt}der}\ {\isacharparenleft}{\kern0pt}\isaconst{JElEq}\ {\isacharbrackleft}{\kern0pt}{\isacharbrackright}{\kern0pt}\ \isaconst{gmlZero}\ {\isacharparenleft}{\kern0pt}\isaconst{gmlSuc}\ \isaconst{gmlZero}{\isacharparenright}{\kern0pt}\ \isaconst{gmlNat}{\isacharparenright}{\kern0pt}}%
}%
\SNIP{Hybrids-Paper-Statements:thm:gpg-codeval-N-rga+1-0}{%
\isakeywordONE{thm}\isamarkupfalse%
\ gpg{\isacharunderscore}{\kern0pt}codeval{\isacharunderscore}{\kern0pt}N{\isacharunderscore}{\kern0pt}rga%
\isanewline%
}%
\SNIP{Hybrids-Paper-Statements:thm:gpg-codeval-N-rga+1-1}{%
\isa{{\isasymlbrakk}\isaconst{gma{\isacharunderscore}{\kern0pt}omhost}\ \isavar{ent}{\isacharsemicolon}{\kern0pt}\ \isaconst{gml{\isacharunderscore}{\kern0pt}der}\ {\isacharparenleft}{\kern0pt}\isaconst{JEl}\ {\isacharbrackleft}{\kern0pt}{\isacharbrackright}{\kern0pt}\ \isavar{c}\ \isaconst{gmlNat}{\isacharparenright}{\kern0pt}{\isasymrbrakk}\ {\isasymLongrightarrow}\ {\isasymexists}{\isacharbang}{\kern0pt}\isabound{n}{\isachardot}{\kern0pt}\ \isaconst{prf{\isacharunderscore}{\kern0pt}derives{\isachardot}{\kern0pt}entails}\ \isaconst{rga{\isachardot}{\kern0pt}derives}\ {\isasymemptyset}\ {\isacharparenleft}{\kern0pt}\isaconst{rga{\isachardot}{\kern0pt}cmVal}\ {\isacharparenleft}{\kern0pt}\isaconst{rga{\isachardot}{\kern0pt}gmkC}\ {\isacharparenleft}{\kern0pt}\isaconst{gms{\isacharunderscore}{\kern0pt}erO}\ \isavar{c}{\isacharparenright}{\kern0pt}\ {\isacharbrackleft}{\kern0pt}{\isacharbrackright}{\kern0pt}{\isacharparenright}{\kern0pt}\ {\isacharparenleft}{\kern0pt}\isactrlbold n\isabound{n}{\isacharparenright}{\kern0pt}{\isacharparenright}{\kern0pt}}%
}%
\SNIP{Hybrids-Paper-Statements:thm:gpg-ctl-T-codeval+1-0}{%
\isakeywordONE{thm}\isamarkupfalse%
\ gpg{\isacharunderscore}{\kern0pt}ctl{\isacharunderscore}{\kern0pt}T{\isacharunderscore}{\kern0pt}codeval%
\isanewline%
}%
\SNIP{Hybrids-Paper-Statements:thm:gpg-ctl-T-codeval+1-1}{%
\isa{\isaconst{gma{\isacharunderscore}{\kern0pt}omhost}\ \isavar{ent}\ {\isasymLongrightarrow}\ {\isacharparenleft}{\kern0pt}THE\ \isabound{n}{\isachardot}{\kern0pt}\ \isavar{ent}\ {\isasymemptyset}\ {\isacharparenleft}{\kern0pt}\isaconst{rga{\isachardot}{\kern0pt}cmVal}\ {\isacharparenleft}{\kern0pt}\isaconst{rga{\isachardot}{\kern0pt}gmkC}\ {\isacharparenleft}{\kern0pt}\isaconst{gms{\isacharunderscore}{\kern0pt}erO}\ \isaconst{gpg{\isacharunderscore}{\kern0pt}ctl{\isacharunderscore}{\kern0pt}T}{\isacharparenright}{\kern0pt}\ {\isacharbrackleft}{\kern0pt}{\isacharbrackright}{\kern0pt}{\isacharparenright}{\kern0pt}\ {\isacharparenleft}{\kern0pt}\isactrlbold n\isabound{n}{\isacharparenright}{\kern0pt}{\isacharparenright}{\kern0pt}{\isacharparenright}{\kern0pt}\ {\isacharequal}{\kern0pt}\ {\isadigit{2}}}%
}%
\SNIP{Hybrids-Paper-Statements:thm:gpg-ctl-refute-PiF+1-0}{%
\isakeywordONE{thm}\isamarkupfalse%
\ gpg{\isacharunderscore}{\kern0pt}ctl{\isacharunderscore}{\kern0pt}refute{\isacharunderscore}{\kern0pt}PiF%
\isanewline%
}%
\SNIP{Hybrids-Paper-Statements:thm:gpg-ctl-refute-PiF+1-1}{%
\isa{\isaconst{gma{\isacharunderscore}{\kern0pt}omhost}\ \isavar{ent}\ {\isasymLongrightarrow}\ {\isasymnot}\ \isavar{ent}\ {\isasymemptyset}\ {\isacharparenleft}{\kern0pt}\isaconst{gmk{\isacharunderscore}{\kern0pt}per}\ {\isacharparenleft}{\kern0pt}\isaconst{gmsPi}\ {\isacharparenleft}{\kern0pt}\isaconst{gmsPi}\ \isaconst{gmsNat}\ \isaconst{gmsNat}{\isacharparenright}{\kern0pt}\ \isaconst{gmsNat}{\isacharparenright}{\kern0pt}\ \isaconst{gmsV}\ {\isacharbrackleft}{\kern0pt}{\isacharbrackright}{\kern0pt}\ {\isacharparenleft}{\kern0pt}\isaconst{rga{\isachardot}{\kern0pt}gmkC}\ {\isacharparenleft}{\kern0pt}\isaconst{gms{\isacharunderscore}{\kern0pt}erO}\ \isaconst{gma{\isacharunderscore}{\kern0pt}ex{\isacharunderscore}{\kern0pt}A{\isadigit{0}}}{\isacharparenright}{\kern0pt}\ {\isacharbrackleft}{\kern0pt}{\isacharbrackright}{\kern0pt}{\isacharparenright}{\kern0pt}\ {\isacharparenleft}{\kern0pt}\isaconst{rga{\isachardot}{\kern0pt}gmkC}\ {\isacharparenleft}{\kern0pt}\isaconst{gms{\isacharunderscore}{\kern0pt}erO}\ \isaconst{gpg{\isacharunderscore}{\kern0pt}ctl{\isacharunderscore}{\kern0pt}A{\isadigit{1}}}{\isacharparenright}{\kern0pt}\ {\isacharbrackleft}{\kern0pt}{\isacharbrackright}{\kern0pt}{\isacharparenright}{\kern0pt}{\isacharparenright}{\kern0pt}}%
}%
\SNIP{Hybrids-Paper-Statements:thm:gpg-codeval-fun-rga+1-0}{%
\isakeywordONE{thm}\isamarkupfalse%
\ gpg{\isacharunderscore}{\kern0pt}codeval{\isacharunderscore}{\kern0pt}fun{\isacharunderscore}{\kern0pt}rga%
\isanewline%
}%
\SNIP{Hybrids-Paper-Statements:thm:gpg-codeval-fun-rga+1-1}{%
\isa{{\isasymlbrakk}\isaconst{gma{\isacharunderscore}{\kern0pt}omhost}\ \isavar{ent}{\isacharsemicolon}{\kern0pt}\ \isaconst{gml{\isacharunderscore}{\kern0pt}der}\ {\isacharparenleft}{\kern0pt}\isaconst{JEl}\ {\isacharbrackleft}{\kern0pt}{\isacharbrackright}{\kern0pt}\ \isavar{f}\ \isaconst{gpg{\isacharunderscore}{\kern0pt}ctl{\isacharunderscore}{\kern0pt}PiNN}{\isacharparenright}{\kern0pt}{\isasymrbrakk}\ {\isasymLongrightarrow}\ {\isasymexists}{\isacharbang}{\kern0pt}\isabound{n}{\isachardot}{\kern0pt}\ \isaconst{prf{\isacharunderscore}{\kern0pt}derives{\isachardot}{\kern0pt}entails}\ \isaconst{rga{\isachardot}{\kern0pt}derives}\ {\isasymemptyset}\ {\isacharparenleft}{\kern0pt}\isaconst{rga{\isachardot}{\kern0pt}cmVal}\ {\isacharparenleft}{\kern0pt}\isaconst{rga{\isachardot}{\kern0pt}cmApp}\ {\isacharparenleft}{\kern0pt}\isaconst{rga{\isachardot}{\kern0pt}gmkC}\ {\isacharparenleft}{\kern0pt}\isaconst{gms{\isacharunderscore}{\kern0pt}erO}\ \isavar{f}{\isacharparenright}{\kern0pt}\ {\isacharbrackleft}{\kern0pt}{\isacharbrackright}{\kern0pt}{\isacharparenright}{\kern0pt}\ {\isacharparenleft}{\kern0pt}\isaconst{rga{\isachardot}{\kern0pt}cmNum}\ {\isacharparenleft}{\kern0pt}\isactrlbold n\isavar{m}{\isacharparenright}{\kern0pt}{\isacharparenright}{\kern0pt}{\isacharparenright}{\kern0pt}\ {\isacharparenleft}{\kern0pt}\isactrlbold n\isabound{n}{\isacharparenright}{\kern0pt}{\isacharparenright}{\kern0pt}}%
}%
\SNIP{Hybrids-Paper-Statements:thm:gma-ex-app-one+1-0}{%
\isakeywordONE{thm}\isamarkupfalse%
\ gma{\isacharunderscore}{\kern0pt}ex{\isacharunderscore}{\kern0pt}app{\isacharunderscore}{\kern0pt}one%
\isanewline%
}%
\SNIP{Hybrids-Paper-Statements:thm:gma-ex-app-one+1-1}{%
\isa{\isaconst{gma{\isacharunderscore}{\kern0pt}omhost}\ \isavar{ent}\ {\isasymLongrightarrow}\ \isavar{ent}\ {\isasymemptyset}\ {\isacharparenleft}{\kern0pt}\isaconst{rga{\isachardot}{\kern0pt}cmVal}\ {\isacharparenleft}{\kern0pt}\isaconst{rga{\isachardot}{\kern0pt}gmkC}\ {\isacharparenleft}{\kern0pt}\isaconst{gms{\isacharunderscore}{\kern0pt}erO}\ {\isacharparenleft}{\kern0pt}\isaconst{gmlApp}\ \isaconst{gma{\isacharunderscore}{\kern0pt}ex{\isacharunderscore}{\kern0pt}A{\isadigit{0}}}\ \isaconst{gma{\isacharunderscore}{\kern0pt}ex{\isacharunderscore}{\kern0pt}sc}{\isacharparenright}{\kern0pt}{\isacharparenright}{\kern0pt}\ {\isacharbrackleft}{\kern0pt}{\isacharbrackright}{\kern0pt}{\isacharparenright}{\kern0pt}\ {\isacharparenleft}{\kern0pt}\isactrlbold n\isavar{n}{\isacharparenright}{\kern0pt}{\isacharparenright}{\kern0pt}\ {\isacharequal}{\kern0pt}\ {\isacharparenleft}{\kern0pt}\isavar{n}\ {\isacharequal}{\kern0pt}\ {\isadigit{1}}{\isacharparenright}{\kern0pt}}%
}%
\SNIP{Hybrids-Paper-Statements:context:gcalc+1-0}{%
\isakeywordONE{context}\isamarkupfalse%
\ gcalc%
}%
\SNIP{Hybrids-Paper-Statements:thm:gpg-pib-hf+1-0}{%
\isakeywordONE{thm}\isamarkupfalse%
\ gpg{\isacharunderscore}{\kern0pt}pib{\isacharunderscore}{\kern0pt}hf%
\isanewline%
}%
\SNIP{Hybrids-Paper-Statements:thm:gpg-pib-hf+1-1}{%
\isa{\isaconst{gcalc}\ \isavar{ent}\ {\isasymLongrightarrow}\ \isaconst{gml{\isacharunderscore}{\kern0pt}pib}\ \isaconst{trmNat}\ {\isacharparenleft}{\kern0pt}\isactrlbold {\isacharequal}{\kern0pt}{\isacharparenright}{\kern0pt}\ \isaconst{rga{\isachardot}{\kern0pt}hfMem}\ {\isacharparenleft}{\kern0pt}{\isacharparenleft}{\kern0pt}\isactrlbold {\isasymcdot}{\isacharparenright}{\kern0pt}\ \isactrlbold A{\isacharparenright}{\kern0pt}\ \isaconst{wft}\ \isaconst{hstep}\ \isavar{ent}\ \isactrlbold {\isadigit{0}}\ \isaconst{rga{\isachardot}{\kern0pt}hfPair}\ \isaconst{rga{\isachardot}{\kern0pt}hfUni}\ \isaconst{rga{\isachardot}{\kern0pt}hfPow}\ \isaconst{rga{\isachardot}{\kern0pt}hfSep}\ \isaconst{rga{\isachardot}{\kern0pt}hfRep}}%
}%
\SNIP{Hybrids-Paper-Statements:thm:gpg-fin-El-hf+1-0}{%
\isakeywordONE{thm}\isamarkupfalse%
\ gpg{\isacharunderscore}{\kern0pt}fin{\isacharunderscore}{\kern0pt}El{\isacharunderscore}{\kern0pt}hf%
\isanewline%
}%
\SNIP{Hybrids-Paper-Statements:thm:gpg-fin-El-hf+1-1}{%
\isa{{\isasymlbrakk}\isaconst{gcalc}\ \isavar{ent}{\isacharsemicolon}{\kern0pt}\ \isaconst{gml{\isacharunderscore}{\kern0pt}der{\isacharunderscore}{\kern0pt}fin}\ {\isacharparenleft}{\kern0pt}\isaconst{JEl}\ {\isacharbrackleft}{\kern0pt}{\isacharbrackright}{\kern0pt}\ \isavar{a}\ \isavar{A}{\isacharparenright}{\kern0pt}{\isasymrbrakk}\ {\isasymLongrightarrow}\ \isavar{ent}\ {\isasymemptyset}\ {\isacharparenleft}{\kern0pt}\isaconst{gpgH{\isachardot}{\kern0pt}gmlUFI{\isachardot}{\kern0pt}gml{\isacharunderscore}{\kern0pt}tT}\ \isavar{A}\ \isactrlbold N{\isacharparenright}{\kern0pt}\isasep\isanewline%
}%
\SNIP{Hybrids-Paper-Statements:thm:gpg-fin-El-hf+1-2}{%
{\isasymlbrakk}\isaconst{gcalc}\ \isavar{ent}{\isacharsemicolon}{\kern0pt}\ \isaconst{gml{\isacharunderscore}{\kern0pt}der{\isacharunderscore}{\kern0pt}fin}\ {\isacharparenleft}{\kern0pt}\isaconst{JEl}\ {\isacharbrackleft}{\kern0pt}{\isacharbrackright}{\kern0pt}\ \isavar{a}\ \isavar{A}{\isacharparenright}{\kern0pt}{\isasymrbrakk}\ {\isasymLongrightarrow}\ \isavar{ent}\ {\isasymemptyset}\ {\isacharparenleft}{\kern0pt}\isaconst{rga{\isachardot}{\kern0pt}hfMem}\ {\isacharparenleft}{\kern0pt}\isaconst{gpgH{\isachardot}{\kern0pt}gmlUFI{\isachardot}{\kern0pt}gml{\isacharunderscore}{\kern0pt}tO}\ \isavar{a}{\isacharparenright}{\kern0pt}\ {\isacharparenleft}{\kern0pt}\isaconst{gpgH{\isachardot}{\kern0pt}gmlUFI{\isachardot}{\kern0pt}gml{\isacharunderscore}{\kern0pt}tT}\ \isavar{A}{\isacharparenright}{\kern0pt}{\isacharparenright}{\kern0pt}}%
}%
\SNIP{Hybrids-Paper-Statements:thm:gpg-fin-ElEq-hf+1-0}{%
\isakeywordONE{thm}\isamarkupfalse%
\ gpg{\isacharunderscore}{\kern0pt}fin{\isacharunderscore}{\kern0pt}ElEq{\isacharunderscore}{\kern0pt}hf%
\isanewline%
}%
\SNIP{Hybrids-Paper-Statements:thm:gpg-fin-ElEq-hf+1-1}{%
\isa{{\isasymlbrakk}\isaconst{gcalc}\ \isavar{ent}{\isacharsemicolon}{\kern0pt}\ \isaconst{gml{\isacharunderscore}{\kern0pt}der{\isacharunderscore}{\kern0pt}fin}\ {\isacharparenleft}{\kern0pt}\isaconst{JElEq}\ {\isacharbrackleft}{\kern0pt}{\isacharbrackright}{\kern0pt}\ \isavar{a}\ \isavar{b}\ \isavar{A}{\isacharparenright}{\kern0pt}{\isasymrbrakk}\ {\isasymLongrightarrow}\ \isavar{ent}\ {\isasymemptyset}\ {\isacharparenleft}{\kern0pt}\isaconst{gpgH{\isachardot}{\kern0pt}gmlUFI{\isachardot}{\kern0pt}gml{\isacharunderscore}{\kern0pt}tO}\ \isavar{a}\ \isactrlbold {\isacharequal}{\kern0pt}\ \isaconst{gpgH{\isachardot}{\kern0pt}gmlUFI{\isachardot}{\kern0pt}gml{\isacharunderscore}{\kern0pt}tO}\ \isavar{b}{\isacharparenright}{\kern0pt}}%
}%
\SNIP{Hybrids-Paper-Statements:thm:gpg-fin-neq-hf+1-0}{%
\isakeywordONE{thm}\isamarkupfalse%
\ gpg{\isacharunderscore}{\kern0pt}fin{\isacharunderscore}{\kern0pt}neq{\isacharunderscore}{\kern0pt}hf%
\isanewline%
}%
\SNIP{Hybrids-Paper-Statements:thm:gpg-fin-neq-hf+1-1}{%
\isa{{\isasymlbrakk}\isaconst{gcalc}\ \isavar{ent}{\isacharsemicolon}{\kern0pt}\ \isaconst{gml{\isacharunderscore}{\kern0pt}der{\isacharunderscore}{\kern0pt}fin}\ {\isacharparenleft}{\kern0pt}\isaconst{JElEq}\ {\isacharbrackleft}{\kern0pt}{\isacharbrackright}{\kern0pt}\ {\isacharparenleft}{\kern0pt}\isaconst{gmlFinEl}\ {\isadigit{2}}\ {\isadigit{0}}{\isacharparenright}{\kern0pt}\ {\isacharparenleft}{\kern0pt}\isaconst{gmlFinEl}\ {\isadigit{2}}\ {\isadigit{1}}{\isacharparenright}{\kern0pt}\ {\isacharparenleft}{\kern0pt}\isaconst{gmlFin}\ {\isadigit{2}}{\isacharparenright}{\kern0pt}{\isacharparenright}{\kern0pt}{\isasymrbrakk}\ {\isasymLongrightarrow}\ \isavar{ent}\ {\isasymemptyset}\ {\isacharparenleft}{\kern0pt}\isactrlbold {\isadigit{0}}\ \isactrlbold {\isacharequal}{\kern0pt}\ \isactrlbold {\isadigit{1}}{\isacharparenright}{\kern0pt}}%
}%
\SNIP{Hybrids-Paper-Statements:thm:gpg-rimp-core-imp+1-0}{%
\isakeywordONE{thm}\isamarkupfalse%
\ gpg{\isacharunderscore}{\kern0pt}rimp{\isacharunderscore}{\kern0pt}core{\isacharunderscore}{\kern0pt}imp%
\isanewline%
}%
\SNIP{Hybrids-Paper-Statements:thm:gpg-rimp-core-imp+1-1}{%
\isa{\isaconst{gcalc}\ \isavar{ent}\ {\isasymLongrightarrow}\ \isaconst{gpg{\isacharunderscore}{\kern0pt}rimp{\isacharunderscore}{\kern0pt}core}\ \isavar{ent}\ {\isacharparenleft}{\kern0pt}\isactrlbold {\isasymlongrightarrow}{\isacharparenright}{\kern0pt}}%
}%
\SNIP{Hybrids-Paper-Statements:thm:gpg-hf-interp+1-0}{%
\isakeywordONE{thm}\isamarkupfalse%
\ gpg{\isacharunderscore}{\kern0pt}hf{\isacharunderscore}{\kern0pt}interp%
\isanewline%
}%
\SNIP{Hybrids-Paper-Statements:thm:gpg-hf-interp+1-1}{%
\isa{{\isasymlbrakk}\isaconst{gcalc}\ \isavar{ent}{\isacharsemicolon}{\kern0pt}\ \isaconst{gzf{\isacharunderscore}{\kern0pt}le}\ \isavar{gp}\ {\isacharbraceleft}{\kern0pt}\isaconst{PNind}{\isacharcomma}{\kern0pt}\ \isaconst{PFound}{\isacharbraceright}{\kern0pt}{\isacharsemicolon}{\kern0pt}\ \isaconst{gzf{\isacharunderscore}{\kern0pt}ent}\ \isavar{gp}\ \isavar{{\isasymGamma}}\ \isavar{c}{\isasymrbrakk}\ {\isasymLongrightarrow}\ \isavar{ent}\ {\isacharparenleft}{\kern0pt}\isaconst{gpg{\isacharunderscore}{\kern0pt}hft}\ {\isacharbar}{\kern0pt}{\isacharbackquote}{\kern0pt}{\isacharbar}{\kern0pt}\ \isavar{{\isasymGamma}}{\isacharparenright}{\kern0pt}\ {\isacharparenleft}{\kern0pt}\isaconst{gpg{\isacharunderscore}{\kern0pt}hft}\ \isavar{c}{\isacharparenright}{\kern0pt}}%
}%
\SNIP{Hybrids-Paper-Statements:thm:gpg-hf-rel-consistent+1-0}{%
\isakeywordONE{thm}\isamarkupfalse%
\ gpg{\isacharunderscore}{\kern0pt}hf{\isacharunderscore}{\kern0pt}rel{\isacharunderscore}{\kern0pt}consistent%
\isanewline%
}%
\SNIP{Hybrids-Paper-Statements:thm:gpg-hf-rel-consistent+1-1}{%
\isa{{\isasymlbrakk}\isaconst{gcalc}\ \isavar{ent}{\isacharsemicolon}{\kern0pt}\ \isaconst{gzf{\isacharunderscore}{\kern0pt}le}\ \isavar{gp}\ {\isacharbraceleft}{\kern0pt}\isaconst{PNind}{\isacharcomma}{\kern0pt}\ \isaconst{PFound}{\isacharbraceright}{\kern0pt}{\isacharsemicolon}{\kern0pt}\ \isaconst{gzf{\isacharunderscore}{\kern0pt}ent}\ \isavar{gp}\ {\isacharbraceleft}{\kern0pt}{\isacharbar}{\kern0pt}{\isacharbar}{\kern0pt}{\isacharbraceright}{\kern0pt}\ {\isacharparenleft}{\kern0pt}\isactrlbold {\isadigit{0}}\ \isactrlbold {\isacharequal}{\kern0pt}\ \isactrlbold {\isadigit{1}}{\isacharparenright}{\kern0pt}{\isasymrbrakk}\ {\isasymLongrightarrow}\ \isavar{ent}\ {\isasymemptyset}\ {\isacharparenleft}{\kern0pt}\isactrlbold {\isadigit{0}}\ \isactrlbold {\isacharequal}{\kern0pt}\ \isactrlbold {\isadigit{1}}{\isacharparenright}{\kern0pt}}%
}%
\SNIP{Hybrids-Paper-Statements:thm:pgf-mem-B-iff+1-0}{%
\isakeywordONE{thm}\isamarkupfalse%
\ pgf{\isacharunderscore}{\kern0pt}mem{\isacharunderscore}{\kern0pt}B{\isacharunderscore}{\kern0pt}iff%
\isanewline%
}%
\SNIP{Hybrids-Paper-Statements:thm:pgf-mem-B-iff+1-1}{%
\isa{{\isasymlbrakk}\isaconst{gcalc}\ \isavar{ent}{\isacharsemicolon}{\kern0pt}\ \isaconst{wfc}\ \isavar{{\isasymGamma}}{\isasymrbrakk}\ {\isasymLongrightarrow}\ \isavar{ent}\ \isavar{{\isasymGamma}}\ {\isacharparenleft}{\kern0pt}\isaconst{rga{\isachardot}{\kern0pt}hcMem}\ \isactrlbold {\isadigit{0}}\ {\isacharparenleft}{\kern0pt}\isaconst{rga{\isachardot}{\kern0pt}pgfC}\ {\isacharparenleft}{\kern0pt}\isactrlbold n\isavar{x}{\isacharparenright}{\kern0pt}{\isacharparenright}{\kern0pt}\ \isactrlbold B{\isacharparenright}{\kern0pt}\ {\isacharequal}{\kern0pt}\ \isavar{ent}\ \isavar{{\isasymGamma}}\ {\isacharparenleft}{\kern0pt}\isactrlbold A\ \isactrlbold {\isasymcdot}\ \isaconst{rga{\isachardot}{\kern0pt}ofam}\ \isavar{x}\ \isactrlbold B{\isacharparenright}{\kern0pt}}%
}%
\SNIP{Hybrids-Paper-Statements:thm:pgf2-mem-B-iff+1-0}{%
\isakeywordONE{thm}\isamarkupfalse%
\ pgf{\isadigit{2}}{\isacharunderscore}{\kern0pt}mem{\isacharunderscore}{\kern0pt}B{\isacharunderscore}{\kern0pt}iff%
\isanewline%
}%
\SNIP{Hybrids-Paper-Statements:thm:pgf2-mem-B-iff+1-1}{%
\isa{{\isasymlbrakk}\isaconst{gcalc}\ \isavar{ent}{\isacharsemicolon}{\kern0pt}\ \isaconst{wfc}\ \isavar{{\isasymGamma}}{\isasymrbrakk}\ {\isasymLongrightarrow}\ \isavar{ent}\ \isavar{{\isasymGamma}}\ {\isacharparenleft}{\kern0pt}\isaconst{rga{\isachardot}{\kern0pt}hcMem}\ \isaconst{rga{\isachardot}{\kern0pt}hcEmpty}\ {\isacharparenleft}{\kern0pt}\isaconst{rga{\isachardot}{\kern0pt}pgfC{\isadigit{2}}}\ {\isacharparenleft}{\kern0pt}\isactrlbold n\isavar{x}{\isacharparenright}{\kern0pt}{\isacharparenright}{\kern0pt}\ \isactrlbold B{\isacharparenright}{\kern0pt}\ {\isacharequal}{\kern0pt}\ \isavar{ent}\ \isavar{{\isasymGamma}}\ {\isacharparenleft}{\kern0pt}\isactrlbold A\ \isactrlbold {\isasymcdot}\ \isaconst{rga{\isachardot}{\kern0pt}ofam}\ \isavar{x}\ \isactrlbold B{\isacharparenright}{\kern0pt}}%
}%
\SNIP{Hybrids-Paper-Statements:thm:pgf2-in-HC+1-0}{%
\isakeywordONE{thm}\isamarkupfalse%
\ pgf{\isadigit{2}}{\isacharunderscore}{\kern0pt}in{\isacharunderscore}{\kern0pt}HC%
\isanewline%
}%
\SNIP{Hybrids-Paper-Statements:thm:pgf2-in-HC+1-1}{%
\isa{{\isasymlbrakk}\isaconst{gcalc}\ \isavar{ent}{\isacharsemicolon}{\kern0pt}\ \isaconst{wfc}\ \isavar{{\isasymGamma}}{\isasymrbrakk}\ {\isasymLongrightarrow}\ \isavar{ent}\ \isavar{{\isasymGamma}}\ {\isacharparenleft}{\kern0pt}\isaconst{rga{\isachardot}{\kern0pt}trmHC}\ \isactrlbold {\isasymcdot}\ \isaconst{rga{\isachardot}{\kern0pt}pgfC{\isadigit{2}}}\ {\isacharparenleft}{\kern0pt}\isactrlbold n\isavar{x}{\isacharparenright}{\kern0pt}{\isacharparenright}{\kern0pt}}%
}%
\SNIP{Hybrids-Paper-Statements:thm:pgf2-hcMem-undecided+1-0}{%
\isakeywordONE{thm}\isamarkupfalse%
\ pgf{\isadigit{2}}{\isacharunderscore}{\kern0pt}hcMem{\isacharunderscore}{\kern0pt}undecided%
\isanewline%
}%
\SNIP{Hybrids-Paper-Statements:thm:pgf2-hcMem-undecided+1-1}{%
\isa{{\isasymlbrakk}\isaconst{gcalc}\ \isavar{ent}{\isacharsemicolon}{\kern0pt}\ {\isasymnot}\ \isavar{ent}\ {\isasymemptyset}\ {\isacharparenleft}{\kern0pt}\isactrlbold A\ \isactrlbold {\isasymcdot}\ \isaconst{rga{\isachardot}{\kern0pt}ofam}\ \isavar{x}\ \isactrlbold B{\isacharparenright}{\kern0pt}{\isasymrbrakk}\ {\isasymLongrightarrow}\ {\isasymnot}\ \isavar{ent}\ {\isasymemptyset}\ {\isacharparenleft}{\kern0pt}\isaconst{rga{\isachardot}{\kern0pt}hcMem}\ \isaconst{rga{\isachardot}{\kern0pt}hcEmpty}\ {\isacharparenleft}{\kern0pt}\isaconst{rga{\isachardot}{\kern0pt}pgfC{\isadigit{2}}}\ {\isacharparenleft}{\kern0pt}\isactrlbold n\isavar{x}{\isacharparenright}{\kern0pt}{\isacharparenright}{\kern0pt}\ \isactrlbold B{\isacharparenright}{\kern0pt}\ {\isasymand}\ \isavar{ent}\ {\isasymemptyset}\ {\isacharparenleft}{\kern0pt}\isaconst{rga{\isachardot}{\kern0pt}trmHC}\ \isactrlbold {\isasymcdot}\ \isaconst{rga{\isachardot}{\kern0pt}hcEmpty}{\isacharparenright}{\kern0pt}\ {\isasymand}\ \isavar{ent}\ {\isasymemptyset}\ {\isacharparenleft}{\kern0pt}\isaconst{rga{\isachardot}{\kern0pt}trmHC}\ \isactrlbold {\isasymcdot}\ \isaconst{rga{\isachardot}{\kern0pt}pgfC{\isadigit{2}}}\ {\isacharparenleft}{\kern0pt}\isactrlbold n\isavar{x}{\isacharparenright}{\kern0pt}{\isacharparenright}{\kern0pt}}%
}%
\SNIP{Hybrids-Paper-Statements:context:gpg-rimp+1-0}{%
\isakeywordONE{context}\isamarkupfalse%
\ gpg{\isacharunderscore}{\kern0pt}rimp%
}%
\SNIP{Hybrids-Paper-Statements:thm:gpg-curry+1-0}{%
\isakeywordONE{thm}\isamarkupfalse%
\ gpg{\isacharunderscore}{\kern0pt}curry%
\isanewline%
}%
\SNIP{Hybrids-Paper-Statements:thm:gpg-curry+1-1}{%
\isa{\isaconst{gpg{\isacharunderscore}{\kern0pt}rimp}\ \isavar{ent}\ \isavar{imp{\isadigit{2}}{\isachardot}{\kern0pt}{\isadigit{0}}}\ {\isasymLongrightarrow}\ \isavar{ent}\ {\isasymemptyset}\ {\isacharparenleft}{\kern0pt}\isactrlbold {\isadigit{0}}\ \isactrlbold {\isacharequal}{\kern0pt}\ \isactrlbold {\isadigit{1}}{\isacharparenright}{\kern0pt}}%
}%
\SNIP{Hybrids-Paper-Statements:context:gml-pib+1-0}{%
\isakeywordONE{context}\isamarkupfalse%
\ gml{\isacharunderscore}{\kern0pt}pib%
}%
\SNIP{Hybrids-Paper-Statements:thm:gpg-sep-eq-dec+1-0}{%
\isakeywordONE{thm}\isamarkupfalse%
\ gpg{\isacharunderscore}{\kern0pt}sep{\isacharunderscore}{\kern0pt}eq{\isacharunderscore}{\kern0pt}dec%
\isanewline%
}%
\SNIP{Hybrids-Paper-Statements:thm:gpg-sep-eq-dec+1-1}{%
\isa{{\isasymlbrakk}\isaconst{gml{\isacharunderscore}{\kern0pt}pib}\ \isavar{sS}\ \isavar{sEq}\ \isavar{sMem}\ \isavar{sAll}\ \isavar{W}\ \isavar{HS}\ \isavar{ent}\ \isavar{sEmp}\ \isavar{sPair}\ \isavar{sUni}\ \isavar{sPow}\ \isavar{sSep}\ \isavar{sRep}{\isacharsemicolon}{\kern0pt}\ \isaconst{wfcW}\ \isavar{W}\ \isavar{{\isasymDelta}}{\isacharsemicolon}{\kern0pt}\ \isavar{ent}\ \isavar{{\isasymDelta}}\ {\isacharparenleft}{\kern0pt}\isavar{sS}\ \isavar{a}{\isacharparenright}{\kern0pt}{\isacharsemicolon}{\kern0pt}\ \isavar{W}\ \isavar{f}{\isacharsemicolon}{\kern0pt}\ {\isasymAnd}\isabound{{\isasymDelta}{\isacharprime}{\kern0pt}}\ \isabound{x}{\isachardot}{\kern0pt}\ {\isasymlbrakk}\isaconst{wfcW}\ \isavar{W}\ \isabound{{\isasymDelta}{\isacharprime}{\kern0pt}}{\isacharsemicolon}{\kern0pt}\ {\isasymAnd}\isabound{{\isasymphi}}{\isachardot}{\kern0pt}\ \isavar{ent}\ \isavar{{\isasymDelta}}\ \isabound{{\isasymphi}}\ {\isasymLongrightarrow}\ \isavar{ent}\ \isabound{{\isasymDelta}{\isacharprime}{\kern0pt}}\ \isabound{{\isasymphi}}{\isacharsemicolon}{\kern0pt}\ \isavar{ent}\ \isabound{{\isasymDelta}{\isacharprime}{\kern0pt}}\ {\isacharparenleft}{\kern0pt}\isavar{sS}\ \isabound{x}{\isacharparenright}{\kern0pt}{\isacharsemicolon}{\kern0pt}\ \isavar{ent}\ \isabound{{\isasymDelta}{\isacharprime}{\kern0pt}}\ {\isacharparenleft}{\kern0pt}\isavar{sMem}\ \isabound{x}\ \isavar{a}{\isacharparenright}{\kern0pt}{\isasymrbrakk}\ {\isasymLongrightarrow}\ \isavar{ent}\ \isabound{{\isasymDelta}{\isacharprime}{\kern0pt}}\ {\isacharparenleft}{\kern0pt}\isavar{f}\ \isactrlbold {\isasymcdot}\ \isabound{x}\ \isactrlbold B{\isacharparenright}{\kern0pt}{\isasymrbrakk}\ {\isasymLongrightarrow}\ \isavar{ent}\ \isavar{{\isasymDelta}}\ {\isacharparenleft}{\kern0pt}\isavar{sS}\ {\isacharparenleft}{\kern0pt}\isavar{sSep}\ \isavar{a}\ \isavar{f}{\isacharparenright}{\kern0pt}{\isacharparenright}{\kern0pt}\isasep\isanewline%
}%
\SNIP{Hybrids-Paper-Statements:thm:gpg-sep-eq-dec+1-2}{%
{\isasymlbrakk}\isaconst{gml{\isacharunderscore}{\kern0pt}pib}\ \isavar{sS}\ \isavar{sEq}\ \isavar{sMem}\ \isavar{sAll}\ \isavar{W}\ \isavar{HS}\ \isavar{ent}\ \isavar{sEmp}\ \isavar{sPair}\ \isavar{sUni}\ \isavar{sPow}\ \isavar{sSep}\ \isavar{sRep}{\isacharsemicolon}{\kern0pt}\ \isaconst{wfcW}\ \isavar{W}\ \isavar{{\isasymDelta}}{\isacharsemicolon}{\kern0pt}\ \isavar{ent}\ \isavar{{\isasymDelta}}\ {\isacharparenleft}{\kern0pt}\isavar{sS}\ \isavar{a}{\isacharparenright}{\kern0pt}{\isacharsemicolon}{\kern0pt}\ \isavar{W}\ \isavar{f}{\isacharsemicolon}{\kern0pt}\ {\isasymAnd}\isabound{{\isasymDelta}{\isacharprime}{\kern0pt}}\ \isabound{x}{\isachardot}{\kern0pt}\ {\isasymlbrakk}\isaconst{wfcW}\ \isavar{W}\ \isabound{{\isasymDelta}{\isacharprime}{\kern0pt}}{\isacharsemicolon}{\kern0pt}\ {\isasymAnd}\isabound{{\isasymphi}}{\isachardot}{\kern0pt}\ \isavar{ent}\ \isavar{{\isasymDelta}}\ \isabound{{\isasymphi}}\ {\isasymLongrightarrow}\ \isavar{ent}\ \isabound{{\isasymDelta}{\isacharprime}{\kern0pt}}\ \isabound{{\isasymphi}}{\isacharsemicolon}{\kern0pt}\ \isavar{ent}\ \isabound{{\isasymDelta}{\isacharprime}{\kern0pt}}\ {\isacharparenleft}{\kern0pt}\isavar{sS}\ \isabound{x}{\isacharparenright}{\kern0pt}{\isacharsemicolon}{\kern0pt}\ \isavar{ent}\ \isabound{{\isasymDelta}{\isacharprime}{\kern0pt}}\ {\isacharparenleft}{\kern0pt}\isavar{sMem}\ \isabound{x}\ \isavar{a}{\isacharparenright}{\kern0pt}{\isasymrbrakk}\ {\isasymLongrightarrow}\ \isavar{ent}\ \isabound{{\isasymDelta}{\isacharprime}{\kern0pt}}\ {\isacharparenleft}{\kern0pt}\isavar{f}\ \isactrlbold {\isasymcdot}\ \isabound{x}\ \isactrlbold B{\isacharparenright}{\kern0pt}{\isasymrbrakk}\ {\isasymLongrightarrow}\ \isavar{ent}\ \isavar{{\isasymDelta}}\ {\isacharparenleft}{\kern0pt}\isavar{sEq}\ {\isacharparenleft}{\kern0pt}\isavar{sSep}\ \isavar{a}\ \isavar{f}{\isacharparenright}{\kern0pt}\ \isavar{a}\ \isactrlbold B{\isacharparenright}{\kern0pt}}%
}%
\SNIP{Hybrids-Paper-Statements:thm:gtg-rz-dec+1-0}{%
\isakeywordONE{thm}\isamarkupfalse%
\ gtg{\isacharunderscore}{\kern0pt}rz{\isacharunderscore}{\kern0pt}dec%
\isanewline%
}%
\SNIP{Hybrids-Paper-Statements:thm:gtg-rz-dec+1-1}{%
\isa{{\isasymlbrakk}\isaconst{gml{\isacharunderscore}{\kern0pt}pib}\ \isavar{sS}\ \isavar{sEq}\ \isavar{sMem}\ \isavar{sAll}\ \isavar{W}\ \isavar{HS}\ \isavar{ent}\ \isavar{sEmp}\ \isavar{sPair}\ \isavar{sUni}\ \isavar{sPow}\ \isavar{sSep}\ \isavar{sRep}{\isacharsemicolon}{\kern0pt}\ \isaconst{zf{\isacharunderscore}{\kern0pt}syntax{\isachardot}{\kern0pt}zz{\isacharunderscore}{\kern0pt}zwf}\ {\isasymlbrace}\isaconst{roNot}{\isasymrbrace}\ {\isasymlbrace}\isaconst{roOr}{\isasymrbrace}\ {\isasymlbrace}\isaconst{roEq}{\isasymrbrace}\ {\isadigit{1}}{\isadigit{0}}\ {\isadigit{1}}{\isadigit{1}}\ \isavar{{\isasymphi}}{\isacharsemicolon}{\kern0pt}\ \isaconst{wfcW}\ \isavar{W}\ \isavar{{\isasymDelta}}{\isacharsemicolon}{\kern0pt}\ {\isasymAnd}\isabound{i}{\isachardot}{\kern0pt}\ \isaconst{free}\ \isabound{i}\ {\isacharparenleft}{\kern0pt}\isaconst{gtg{\isacharunderscore}{\kern0pt}rz}\ \isavar{k}\ \isavar{{\isasymphi}}{\isacharparenright}{\kern0pt}\ {\isasymLongrightarrow}\ \isavar{ent}\ \isavar{{\isasymDelta}}\ {\isacharparenleft}{\kern0pt}\isavar{sS}\ {\isacharparenleft}{\kern0pt}\isavar{{\isasymsigma}}\ \isabound{i}{\isacharparenright}{\kern0pt}{\isacharparenright}{\kern0pt}{\isasymrbrakk}\ {\isasymLongrightarrow}\ \isavar{ent}\ \isavar{{\isasymDelta}}\ {\isacharparenleft}{\kern0pt}\isavar{{\isasymsigma}}\ {\isasymdownharpoonleft}\ \isaconst{gset{\isacharunderscore}{\kern0pt}ops{\isachardot}{\kern0pt}gz{\isacharunderscore}{\kern0pt}tr}\ \isavar{sEq}\ \isavar{sMem}\ \isavar{sAll}\ {\isacharparenleft}{\kern0pt}\isaconst{gtg{\isacharunderscore}{\kern0pt}rz}\ \isavar{k}\ \isavar{{\isasymphi}}{\isacharparenright}{\kern0pt}\ \isactrlbold B{\isacharparenright}{\kern0pt}}%
}%
\SNIP{Hybrids-Paper-Statements:thm:gtg-zd0-abs4+1-0}{%
\isakeywordONE{thm}\isamarkupfalse%
\ gtg{\isacharunderscore}{\kern0pt}zd{\isadigit{0}}{\isacharunderscore}{\kern0pt}abs{\isadigit{4}}%
\isanewline%
}%
\SNIP{Hybrids-Paper-Statements:thm:gtg-zd0-abs4+1-1}{%
\isa{{\isasymlbrakk}\isaconst{gml{\isacharunderscore}{\kern0pt}pib}\ \isavar{sS}\ \isavar{sEq}\ \isavar{sMem}\ \isavar{sAll}\ \isavar{W}\ \isavar{HS}\ \isavar{ent}\ \isavar{sEmp}\ \isavar{sPair}\ \isavar{sUni}\ \isavar{sPow}\ \isavar{sSep}\ \isavar{sRep}{\isacharsemicolon}{\kern0pt}\ \isaconst{gtg{\isacharunderscore}{\kern0pt}zd{\isadigit{0}}}\ \isavar{{\isasymphi}}{\isacharsemicolon}{\kern0pt}\ \isaconst{wfcW}\ \isavar{W}\ \isavar{{\isasymDelta}}{\isacharsemicolon}{\kern0pt}\ \isavar{ent}\ \isavar{{\isasymDelta}}\ {\isacharparenleft}{\kern0pt}\isavar{sS}\ {\isacharparenleft}{\kern0pt}\isavar{{\isasymsigma}}\ \isavar{k}{\isacharparenright}{\kern0pt}{\isacharparenright}{\kern0pt}{\isacharsemicolon}{\kern0pt}\ \isavar{ent}\ \isavar{{\isasymDelta}}\ {\isacharparenleft}{\kern0pt}\isaconst{gset{\isacharunderscore}{\kern0pt}ops{\isachardot}{\kern0pt}gml{\isacharunderscore}{\kern0pt}uTr}\ \isavar{sMem}\ \isavar{sAll}\ {\isacharparenleft}{\kern0pt}\isavar{{\isasymsigma}}\ \isavar{k}{\isacharparenright}{\kern0pt}{\isacharparenright}{\kern0pt}{\isacharsemicolon}{\kern0pt}\ {\isasymAnd}\isabound{i}{\isachardot}{\kern0pt}\ \isaconst{free}\ \isabound{i}\ \isavar{{\isasymphi}}\ {\isasymLongrightarrow}\ \isavar{ent}\ \isavar{{\isasymDelta}}\ {\isacharparenleft}{\kern0pt}\isavar{sMem}\ {\isacharparenleft}{\kern0pt}\isavar{{\isasymsigma}}\ \isabound{i}{\isacharparenright}{\kern0pt}\ {\isacharparenleft}{\kern0pt}\isavar{{\isasymsigma}}\ \isavar{k}{\isacharparenright}{\kern0pt}{\isacharparenright}{\kern0pt}{\isasymrbrakk}\ {\isasymLongrightarrow}\ {\isacharparenleft}{\kern0pt}\isavar{ent}\ \isavar{{\isasymDelta}}\ {\isacharparenleft}{\kern0pt}\isavar{{\isasymsigma}}\ {\isasymdownharpoonleft}\ \isaconst{gset{\isacharunderscore}{\kern0pt}ops{\isachardot}{\kern0pt}gz{\isacharunderscore}{\kern0pt}tr}\ \isavar{sEq}\ \isavar{sMem}\ \isavar{sAll}\ \isavar{{\isasymphi}}{\isacharparenright}{\kern0pt}\ {\isasymlongrightarrow}\ \isavar{ent}\ \isavar{{\isasymDelta}}\ {\isacharparenleft}{\kern0pt}\isavar{{\isasymsigma}}\ {\isasymdownharpoonleft}\ \isaconst{gset{\isacharunderscore}{\kern0pt}ops{\isachardot}{\kern0pt}gz{\isacharunderscore}{\kern0pt}tr}\ \isavar{sEq}\ \isavar{sMem}\ \isavar{sAll}\ {\isacharparenleft}{\kern0pt}\isaconst{gtg{\isacharunderscore}{\kern0pt}rz}\ \isavar{k}\ \isavar{{\isasymphi}}{\isacharparenright}{\kern0pt}{\isacharparenright}{\kern0pt}{\isacharparenright}{\kern0pt}\ {\isasymand}\ {\isacharparenleft}{\kern0pt}\isavar{ent}\ \isavar{{\isasymDelta}}\ {\isacharparenleft}{\kern0pt}\isavar{{\isasymsigma}}\ {\isasymdownharpoonleft}\ \isaconst{gset{\isacharunderscore}{\kern0pt}ops{\isachardot}{\kern0pt}gz{\isacharunderscore}{\kern0pt}tr}\ \isavar{sEq}\ \isavar{sMem}\ \isavar{sAll}\ {\isacharparenleft}{\kern0pt}\isaconst{gtg{\isacharunderscore}{\kern0pt}rz}\ \isavar{k}\ \isavar{{\isasymphi}}{\isacharparenright}{\kern0pt}{\isacharparenright}{\kern0pt}\ {\isasymlongrightarrow}\ \isavar{ent}\ \isavar{{\isasymDelta}}\ {\isacharparenleft}{\kern0pt}\isavar{{\isasymsigma}}\ {\isasymdownharpoonleft}\ \isaconst{gset{\isacharunderscore}{\kern0pt}ops{\isachardot}{\kern0pt}gz{\isacharunderscore}{\kern0pt}tr}\ \isavar{sEq}\ \isavar{sMem}\ \isavar{sAll}\ \isavar{{\isasymphi}}{\isacharparenright}{\kern0pt}{\isacharparenright}{\kern0pt}\ {\isasymand}\ {\isacharparenleft}{\kern0pt}\isavar{ent}\ \isavar{{\isasymDelta}}\ {\isacharparenleft}{\kern0pt}\isactrlbold {\isasymnot}\isavar{{\isasymsigma}}\ {\isasymdownharpoonleft}\ \isaconst{gset{\isacharunderscore}{\kern0pt}ops{\isachardot}{\kern0pt}gz{\isacharunderscore}{\kern0pt}tr}\ \isavar{sEq}\ \isavar{sMem}\ \isavar{sAll}\ \isavar{{\isasymphi}}{\isacharparenright}{\kern0pt}\ {\isasymlongrightarrow}\ \isavar{ent}\ \isavar{{\isasymDelta}}\ {\isacharparenleft}{\kern0pt}\isactrlbold {\isasymnot}\isavar{{\isasymsigma}}\ {\isasymdownharpoonleft}\ \isaconst{gset{\isacharunderscore}{\kern0pt}ops{\isachardot}{\kern0pt}gz{\isacharunderscore}{\kern0pt}tr}\ \isavar{sEq}\ \isavar{sMem}\ \isavar{sAll}\ {\isacharparenleft}{\kern0pt}\isaconst{gtg{\isacharunderscore}{\kern0pt}rz}\ \isavar{k}\ \isavar{{\isasymphi}}{\isacharparenright}{\kern0pt}{\isacharparenright}{\kern0pt}{\isacharparenright}{\kern0pt}\ {\isasymand}\ {\isacharparenleft}{\kern0pt}\isavar{ent}\ \isavar{{\isasymDelta}}\ {\isacharparenleft}{\kern0pt}\isactrlbold {\isasymnot}\isavar{{\isasymsigma}}\ {\isasymdownharpoonleft}\ \isaconst{gset{\isacharunderscore}{\kern0pt}ops{\isachardot}{\kern0pt}gz{\isacharunderscore}{\kern0pt}tr}\ \isavar{sEq}\ \isavar{sMem}\ \isavar{sAll}\ {\isacharparenleft}{\kern0pt}\isaconst{gtg{\isacharunderscore}{\kern0pt}rz}\ \isavar{k}\ \isavar{{\isasymphi}}{\isacharparenright}{\kern0pt}{\isacharparenright}{\kern0pt}\ {\isasymlongrightarrow}\ \isavar{ent}\ \isavar{{\isasymDelta}}\ {\isacharparenleft}{\kern0pt}\isactrlbold {\isasymnot}\isavar{{\isasymsigma}}\ {\isasymdownharpoonleft}\ \isaconst{gset{\isacharunderscore}{\kern0pt}ops{\isachardot}{\kern0pt}gz{\isacharunderscore}{\kern0pt}tr}\ \isavar{sEq}\ \isavar{sMem}\ \isavar{sAll}\ \isavar{{\isasymphi}}{\isacharparenright}{\kern0pt}{\isacharparenright}{\kern0pt}}%
}%
\SNIP{Hybrids-Paper-Statements:thm:gtg-rel-rep+1-0}{%
\isakeywordONE{thm}\isamarkupfalse%
\ gtg{\isacharunderscore}{\kern0pt}rel{\isacharunderscore}{\kern0pt}rep%
\isanewline%
}%
\SNIP{Hybrids-Paper-Statements:thm:gtg-rel-rep+1-1}{%
\isa{{\isasymlbrakk}\isaconst{gml{\isacharunderscore}{\kern0pt}pib}\ \isavar{sS}\ \isavar{sEq}\ \isavar{sMem}\ \isavar{sAll}\ \isavar{W}\ \isavar{HS}\ \isavar{ent}\ \isavar{sEmp}\ \isavar{sPair}\ \isavar{sUni}\ \isavar{sPow}\ \isavar{sSep}\ \isavar{sRep}{\isacharsemicolon}{\kern0pt}\ \isaconst{zf{\isacharunderscore}{\kern0pt}syntax{\isachardot}{\kern0pt}zz{\isacharunderscore}{\kern0pt}zwf}\ {\isasymlbrace}\isaconst{roNot}{\isasymrbrace}\ {\isasymlbrace}\isaconst{roOr}{\isasymrbrace}\ {\isasymlbrace}\isaconst{roEq}{\isasymrbrace}\ {\isadigit{1}}{\isadigit{0}}\ {\isadigit{1}}{\isadigit{1}}\ \isavar{{\isasymphi}}{\isacharsemicolon}{\kern0pt}\ \isaconst{wfcW}\ \isavar{W}\ \isavar{{\isasymDelta}}{\isacharsemicolon}{\kern0pt}\ {\isasymAnd}\isabound{i}{\isachardot}{\kern0pt}\ \isavar{ent}\ \isavar{{\isasymDelta}}\ {\isacharparenleft}{\kern0pt}\isavar{sS}\ {\isacharparenleft}{\kern0pt}\isavar{{\isasymsigma}}\ \isabound{i}{\isacharparenright}{\kern0pt}{\isacharparenright}{\kern0pt}{\isacharsemicolon}{\kern0pt}\ \isavar{{\isasymsigma}}\ \isavar{K}\ {\isacharequal}{\kern0pt}\ \isavar{U}{\isacharsemicolon}{\kern0pt}\ \isavar{ent}\ \isavar{{\isasymDelta}}\ {\isacharparenleft}{\kern0pt}\isaconst{gset{\isacharunderscore}{\kern0pt}ops{\isachardot}{\kern0pt}gml{\isacharunderscore}{\kern0pt}Univ{\isadigit{0}}}\ \isavar{sEq}\ \isavar{sMem}\ \isavar{sAll}\ \isavar{U}{\isacharparenright}{\kern0pt}{\isasymrbrakk}\ {\isasymLongrightarrow}\ \isavar{ent}\ \isavar{{\isasymDelta}}\ {\isacharparenleft}{\kern0pt}\isaconst{gset{\isacharunderscore}{\kern0pt}ops{\isachardot}{\kern0pt}gtg{\isacharunderscore}{\kern0pt}R}\ \isavar{sEq}\ \isavar{sMem}\ \isavar{sAll}\ \isavar{K}\ \isavar{{\isasymsigma}}\ {\isacharparenleft}{\kern0pt}\isaconst{zf{\isacharunderscore}{\kern0pt}syntax{\isachardot}{\kern0pt}zf{\isacharunderscore}{\kern0pt}rep}\ {\isasymlbrace}\isaconst{roNot}{\isasymrbrace}\ {\isasymlbrace}\isaconst{roOr}{\isasymrbrace}\ {\isasymlbrace}\isaconst{roEq}{\isasymrbrace}\ {\isadigit{1}}{\isadigit{0}}\ {\isadigit{1}}{\isadigit{1}}\ \isavar{{\isasymphi}}{\isacharparenright}{\kern0pt}{\isacharparenright}{\kern0pt}}%
}%
\SNIP{Hybrids-Paper-Statements:thm:gtg-Univ0-down+1-0}{%
\isakeywordONE{thm}\isamarkupfalse%
\ gtg{\isacharunderscore}{\kern0pt}Univ{\isadigit{0}}{\isacharunderscore}{\kern0pt}down%
\isanewline%
}%
\SNIP{Hybrids-Paper-Statements:thm:gtg-Univ0-down+1-1}{%
\isa{{\isasymlbrakk}\isaconst{gml{\isacharunderscore}{\kern0pt}pib}\ \isavar{sS}\ \isavar{sEq}\ \isavar{sMem}\ \isavar{sAll}\ \isavar{W}\ \isavar{HS}\ \isavar{ent}\ \isavar{sEmp}\ \isavar{sPair}\ \isavar{sUni}\ \isavar{sPow}\ \isavar{sSep}\ \isavar{sRep}{\isacharsemicolon}{\kern0pt}\ \isaconst{wfcW}\ \isavar{W}\ \isavar{{\isasymDelta}}{\isacharsemicolon}{\kern0pt}\ \isavar{ent}\ \isavar{{\isasymDelta}}\ {\isacharparenleft}{\kern0pt}\isavar{sS}\ \isavar{U}{\isacharparenright}{\kern0pt}{\isacharsemicolon}{\kern0pt}\ \isavar{ent}\ \isavar{{\isasymDelta}}\ {\isacharparenleft}{\kern0pt}\isaconst{gset{\isacharunderscore}{\kern0pt}ops{\isachardot}{\kern0pt}gml{\isacharunderscore}{\kern0pt}Univ{\isadigit{0}}}\ \isavar{sEq}\ \isavar{sMem}\ \isavar{sAll}\ \isavar{U}{\isacharparenright}{\kern0pt}{\isacharsemicolon}{\kern0pt}\ \isavar{ent}\ \isavar{{\isasymDelta}}\ {\isacharparenleft}{\kern0pt}\isavar{sS}\ \isavar{u}{\isacharparenright}{\kern0pt}{\isacharsemicolon}{\kern0pt}\ \isavar{ent}\ \isavar{{\isasymDelta}}\ {\isacharparenleft}{\kern0pt}\isavar{sMem}\ \isavar{u}\ \isavar{U}{\isacharparenright}{\kern0pt}{\isacharsemicolon}{\kern0pt}\ \isavar{ent}\ \isavar{{\isasymDelta}}\ {\isacharparenleft}{\kern0pt}\isaconst{gset{\isacharunderscore}{\kern0pt}ops{\isachardot}{\kern0pt}gml{\isacharunderscore}{\kern0pt}Univ{\isadigit{0}}}\ \isavar{sEq}\ \isavar{sMem}\ \isavar{sAll}\ \isavar{u}{\isacharparenright}{\kern0pt}{\isasymrbrakk}\ {\isasymLongrightarrow}\ \isavar{ent}\ \isavar{{\isasymDelta}}\ {\isacharparenleft}{\kern0pt}\isaconst{gzms}\ {\isacharbrackleft}{\kern0pt}\isavar{u}{\isacharcomma}{\kern0pt}\ \isavar{U}{\isacharbrackright}{\kern0pt}\ {\isasymdownharpoonleft}\ \isaconst{gset{\isacharunderscore}{\kern0pt}ops{\isachardot}{\kern0pt}gz{\isacharunderscore}{\kern0pt}tr}\ \isavar{sEq}\ \isavar{sMem}\ \isavar{sAll}\ {\isacharparenleft}{\kern0pt}\isaconst{gtg{\isacharunderscore}{\kern0pt}rz}\ {\isadigit{1}}\ \isaconst{gtg{\isacharunderscore}{\kern0pt}cUniv{\isadigit{0}}}{\isacharparenright}{\kern0pt}{\isacharparenright}{\kern0pt}}%
}%
\SNIP{Hybrids-Paper-Statements:thm:gtg-T-rel-gen+1-0}{%
\isakeywordONE{thm}\isamarkupfalse%
\ gtg{\isacharunderscore}{\kern0pt}T{\isacharunderscore}{\kern0pt}rel{\isacharunderscore}{\kern0pt}gen%
\isanewline%
}%
\SNIP{Hybrids-Paper-Statements:thm:gtg-T-rel-gen+1-1}{%
\isa{{\isasymlbrakk}\isaconst{gml{\isacharunderscore}{\kern0pt}pib}\ \isavar{sS}\ \isavar{sEq}\ \isavar{sMem}\ \isavar{sAll}\ \isavar{W}\ \isavar{HS}\ \isavar{ent}\ \isavar{sEmp}\ \isavar{sPair}\ \isavar{sUni}\ \isavar{sPow}\ \isavar{sSep}\ \isavar{sRep}{\isacharsemicolon}{\kern0pt}\ \isaconst{wfcW}\ \isavar{W}\ \isavar{{\isasymGamma}}{\isacharsemicolon}{\kern0pt}\ \isavar{ent}\ \isavar{{\isasymGamma}}\ {\isacharparenleft}{\kern0pt}\isaconst{gset{\isacharunderscore}{\kern0pt}ops{\isachardot}{\kern0pt}gtg{\isacharunderscore}{\kern0pt}T}\ \isavar{sEq}\ \isavar{sMem}\ \isavar{sAll}\ {\isacharparenleft}{\kern0pt}\isaconst{Suc}\ \isavar{k}{\isacharparenright}{\kern0pt}{\isacharparenright}{\kern0pt}{\isacharsemicolon}{\kern0pt}\ {\isasymAnd}\isabound{{\isasymDelta}}\ \isabound{V}{\isachardot}{\kern0pt}\ {\isasymlbrakk}\isaconst{wfcW}\ \isavar{W}\ \isabound{{\isasymDelta}}{\isacharsemicolon}{\kern0pt}\ \isavar{ent}\ \isabound{{\isasymDelta}}\ {\isacharparenleft}{\kern0pt}\isavar{sS}\ \isabound{V}{\isacharparenright}{\kern0pt}{\isacharsemicolon}{\kern0pt}\ \isavar{ent}\ \isabound{{\isasymDelta}}\ {\isacharparenleft}{\kern0pt}\isaconst{gset{\isacharunderscore}{\kern0pt}ops{\isachardot}{\kern0pt}gml{\isacharunderscore}{\kern0pt}Univ{\isadigit{0}}}\ \isavar{sEq}\ \isavar{sMem}\ \isavar{sAll}\ \isabound{V}{\isacharparenright}{\kern0pt}{\isasymrbrakk}\ {\isasymLongrightarrow}\ \isavar{ent}\ \isabound{{\isasymDelta}}\ {\isacharparenleft}{\kern0pt}\isaconst{gzms}\ {\isacharbrackleft}{\kern0pt}\isabound{V}{\isacharbrackright}{\kern0pt}\ {\isasymdownharpoonleft}\ \isaconst{gset{\isacharunderscore}{\kern0pt}ops{\isachardot}{\kern0pt}gz{\isacharunderscore}{\kern0pt}tr}\ \isavar{sEq}\ \isavar{sMem}\ \isavar{sAll}\ {\isacharparenleft}{\kern0pt}\isaconst{gtg{\isacharunderscore}{\kern0pt}rz}\ {\isadigit{0}}\ \isavar{ax}{\isacharparenright}{\kern0pt}{\isacharparenright}{\kern0pt}{\isasymrbrakk}\ {\isasymLongrightarrow}\ \isavar{ent}\ \isavar{{\isasymGamma}}\ {\isacharparenleft}{\kern0pt}\isaconst{gset{\isacharunderscore}{\kern0pt}ops{\isachardot}{\kern0pt}gz{\isacharunderscore}{\kern0pt}tr}\ \isavar{sEq}\ \isavar{sMem}\ \isavar{sAll}\ {\isacharparenleft}{\kern0pt}\isaconst{gtg{\isacharunderscore}{\kern0pt}cRM}\ \isavar{k}\ \isavar{ax}{\isacharparenright}{\kern0pt}{\isacharparenright}{\kern0pt}}%
}%
\SNIP{Hybrids-Paper-Statements:context:gml-nat+1-0}{%
\isakeywordONE{context}\isamarkupfalse%
\ gml{\isacharunderscore}{\kern0pt}nat%
}%
\SNIP{Hybrids-Paper-Statements:thm:gpg-inf-ne0-neq+1-0}{%
\isakeywordONE{thm}\isamarkupfalse%
\ gpg{\isacharunderscore}{\kern0pt}inf{\isacharunderscore}{\kern0pt}ne{\isadigit{0}}{\isacharunderscore}{\kern0pt}neq%
\isanewline%
}%
\SNIP{Hybrids-Paper-Statements:thm:gpg-inf-ne0-neq+1-1}{%
\isa{{\isasymlbrakk}\isaconst{gml{\isacharunderscore}{\kern0pt}nat}\ \isavar{sS}\ \isavar{sEq}\ \isavar{sMem}\ \isavar{sAll}\ \isavar{W}\ \isavar{HS}\ \isavar{ent}\ \isavar{sEmp}\ \isavar{sPair}\ \isavar{sUni}\ \isavar{sPow}\ \isavar{sSep}\ \isavar{sRep}\ \isavar{sOmg}{\isacharsemicolon}{\kern0pt}\ \isaconst{wfcW}\ \isavar{W}\ \isavar{{\isasymDelta}}{\isasymrbrakk}\ {\isasymLongrightarrow}\ \isavar{ent}\ \isavar{{\isasymDelta}}\ {\isacharparenleft}{\kern0pt}\isavar{sEq}\ {\isacharparenleft}{\kern0pt}\isavar{sSep}\ {\isacharparenleft}{\kern0pt}\isaconst{gml{\isacharunderscore}{\kern0pt}nat{\isachardot}{\kern0pt}gml{\isacharunderscore}{\kern0pt}N}\ \isavar{sMem}\ \isavar{sAll}\ \isavar{sEmp}\ \isavar{sPair}\ \isavar{sUni}\ \isavar{sPow}\ \isavar{sSep}\ \isavar{sOmg}{\isacharparenright}{\kern0pt}\ {\isacharparenleft}{\kern0pt}\isactrlbold {\isasymlambda}{\isacharparenleft}{\kern0pt}\isactrlbold {\isasymnot}\isavar{sEq}\ \isactrlbold v\isactrlsub {\isadigit{0}}\ \isavar{sEmp}{\isacharparenright}{\kern0pt}{\isacharparenright}{\kern0pt}{\isacharparenright}{\kern0pt}\ {\isacharparenleft}{\kern0pt}\isaconst{gml{\isacharunderscore}{\kern0pt}nat{\isachardot}{\kern0pt}gml{\isacharunderscore}{\kern0pt}N}\ \isavar{sMem}\ \isavar{sAll}\ \isavar{sEmp}\ \isavar{sPair}\ \isavar{sUni}\ \isavar{sPow}\ \isavar{sSep}\ \isavar{sOmg}{\isacharparenright}{\kern0pt}\ \isactrlbold B{\isacharparenright}{\kern0pt}\isasep\isanewline%
}%
\SNIP{Hybrids-Paper-Statements:thm:gpg-inf-ne0-neq+1-2}{%
{\isasymlbrakk}\isaconst{gml{\isacharunderscore}{\kern0pt}nat}\ \isavar{sS}\ \isavar{sEq}\ \isavar{sMem}\ \isavar{sAll}\ \isavar{W}\ \isavar{HS}\ \isavar{ent}\ \isavar{sEmp}\ \isavar{sPair}\ \isavar{sUni}\ \isavar{sPow}\ \isavar{sSep}\ \isavar{sRep}\ \isavar{sOmg}{\isacharsemicolon}{\kern0pt}\ \isaconst{wfcW}\ \isavar{W}\ \isavar{{\isasymDelta}}{\isasymrbrakk}\ {\isasymLongrightarrow}\ \isavar{ent}\ \isavar{{\isasymDelta}}\ {\isacharparenleft}{\kern0pt}\isactrlbold {\isasymnot}\isavar{sEq}\ {\isacharparenleft}{\kern0pt}\isavar{sSep}\ {\isacharparenleft}{\kern0pt}\isaconst{gml{\isacharunderscore}{\kern0pt}nat{\isachardot}{\kern0pt}gml{\isacharunderscore}{\kern0pt}N}\ \isavar{sMem}\ \isavar{sAll}\ \isavar{sEmp}\ \isavar{sPair}\ \isavar{sUni}\ \isavar{sPow}\ \isavar{sSep}\ \isavar{sOmg}{\isacharparenright}{\kern0pt}\ {\isacharparenleft}{\kern0pt}\isactrlbold {\isasymlambda}{\isacharparenleft}{\kern0pt}\isactrlbold {\isasymnot}\isavar{sEq}\ \isactrlbold v\isactrlsub {\isadigit{0}}\ \isavar{sEmp}{\isacharparenright}{\kern0pt}{\isacharparenright}{\kern0pt}{\isacharparenright}{\kern0pt}\ {\isacharparenleft}{\kern0pt}\isaconst{gml{\isacharunderscore}{\kern0pt}nat{\isachardot}{\kern0pt}gml{\isacharunderscore}{\kern0pt}N}\ \isavar{sMem}\ \isavar{sAll}\ \isavar{sEmp}\ \isavar{sPair}\ \isavar{sUni}\ \isavar{sPow}\ \isavar{sSep}\ \isavar{sOmg}{\isacharparenright}{\kern0pt}{\isacharparenright}{\kern0pt}}%
}%
\SNIP{Hybrids-Paper-Statements:thm:gpg-inf-refl-eq+1-0}{%
\isakeywordONE{thm}\isamarkupfalse%
\ gpg{\isacharunderscore}{\kern0pt}inf{\isacharunderscore}{\kern0pt}refl{\isacharunderscore}{\kern0pt}eq%
\isanewline%
}%
\SNIP{Hybrids-Paper-Statements:thm:gpg-inf-refl-eq+1-1}{%
\isa{{\isasymlbrakk}\isaconst{gml{\isacharunderscore}{\kern0pt}nat}\ \isavar{sS}\ \isavar{sEq}\ \isavar{sMem}\ \isavar{sAll}\ \isavar{W}\ \isavar{HS}\ \isavar{ent}\ \isavar{sEmp}\ \isavar{sPair}\ \isavar{sUni}\ \isavar{sPow}\ \isavar{sSep}\ \isavar{sRep}\ \isavar{sOmg}{\isacharsemicolon}{\kern0pt}\ \isaconst{wfcW}\ \isavar{W}\ \isavar{{\isasymDelta}}{\isasymrbrakk}\ {\isasymLongrightarrow}\ \isavar{ent}\ \isavar{{\isasymDelta}}\ {\isacharparenleft}{\kern0pt}\isavar{sEq}\ {\isacharparenleft}{\kern0pt}\isavar{sSep}\ {\isacharparenleft}{\kern0pt}\isaconst{gml{\isacharunderscore}{\kern0pt}nat{\isachardot}{\kern0pt}gml{\isacharunderscore}{\kern0pt}N}\ \isavar{sMem}\ \isavar{sAll}\ \isavar{sEmp}\ \isavar{sPair}\ \isavar{sUni}\ \isavar{sPow}\ \isavar{sSep}\ \isavar{sOmg}{\isacharparenright}{\kern0pt}\ {\isacharparenleft}{\kern0pt}\isactrlbold {\isasymlambda}\isavar{sEq}\ \isactrlbold v\isactrlsub {\isadigit{0}}\ \isactrlbold v\isactrlsub {\isadigit{0}}{\isacharparenright}{\kern0pt}{\isacharparenright}{\kern0pt}\ {\isacharparenleft}{\kern0pt}\isaconst{gml{\isacharunderscore}{\kern0pt}nat{\isachardot}{\kern0pt}gml{\isacharunderscore}{\kern0pt}N}\ \isavar{sMem}\ \isavar{sAll}\ \isavar{sEmp}\ \isavar{sPair}\ \isavar{sUni}\ \isavar{sPow}\ \isavar{sSep}\ \isavar{sOmg}{\isacharparenright}{\kern0pt}\ \isactrlbold B{\isacharparenright}{\kern0pt}\isasep\isanewline%
}%
\SNIP{Hybrids-Paper-Statements:thm:gpg-inf-refl-eq+1-2}{%
{\isasymlbrakk}\isaconst{gml{\isacharunderscore}{\kern0pt}nat}\ \isavar{sS}\ \isavar{sEq}\ \isavar{sMem}\ \isavar{sAll}\ \isavar{W}\ \isavar{HS}\ \isavar{ent}\ \isavar{sEmp}\ \isavar{sPair}\ \isavar{sUni}\ \isavar{sPow}\ \isavar{sSep}\ \isavar{sRep}\ \isavar{sOmg}{\isacharsemicolon}{\kern0pt}\ \isaconst{wfcW}\ \isavar{W}\ \isavar{{\isasymDelta}}{\isasymrbrakk}\ {\isasymLongrightarrow}\ \isavar{ent}\ \isavar{{\isasymDelta}}\ {\isacharparenleft}{\kern0pt}\isavar{sEq}\ {\isacharparenleft}{\kern0pt}\isavar{sSep}\ {\isacharparenleft}{\kern0pt}\isaconst{gml{\isacharunderscore}{\kern0pt}nat{\isachardot}{\kern0pt}gml{\isacharunderscore}{\kern0pt}N}\ \isavar{sMem}\ \isavar{sAll}\ \isavar{sEmp}\ \isavar{sPair}\ \isavar{sUni}\ \isavar{sPow}\ \isavar{sSep}\ \isavar{sOmg}{\isacharparenright}{\kern0pt}\ {\isacharparenleft}{\kern0pt}\isactrlbold {\isasymlambda}\isavar{sEq}\ \isactrlbold v\isactrlsub {\isadigit{0}}\ \isactrlbold v\isactrlsub {\isadigit{0}}{\isacharparenright}{\kern0pt}{\isacharparenright}{\kern0pt}\ {\isacharparenleft}{\kern0pt}\isaconst{gml{\isacharunderscore}{\kern0pt}nat{\isachardot}{\kern0pt}gml{\isacharunderscore}{\kern0pt}N}\ \isavar{sMem}\ \isavar{sAll}\ \isavar{sEmp}\ \isavar{sPair}\ \isavar{sUni}\ \isavar{sPow}\ \isavar{sSep}\ \isavar{sOmg}{\isacharparenright}{\kern0pt}{\isacharparenright}{\kern0pt}}%
}%
\SNIP{Hybrids-Paper-Statements:setup:b69174ab8105f4cd-0-0}{%
hps{\isacharunderscore}{\kern0pt}prefer\ {\isacharbrackleft}{\kern0pt}{\isachardoublequote}{\kern0pt}grk{\isacharunderscore}{\kern0pt}ex{\isacharunderscore}{\kern0pt}A{\isadigit{0}}{\isachardoublequote}{\kern0pt}{\isacharcomma}{\kern0pt}\ {\isachardoublequote}{\kern0pt}grk{\isacharunderscore}{\kern0pt}ex{\isacharunderscore}{\kern0pt}id{\isachardoublequote}{\kern0pt}{\isacharcomma}{\kern0pt}\ {\isachardoublequote}{\kern0pt}gpg{\isacharunderscore}{\kern0pt}ctl{\isacharunderscore}{\kern0pt}PiNN{\isachardoublequote}{\kern0pt}{\isacharbrackright}{\kern0pt}%
}%
\SNIP{Hybrids-Paper-Statements:setup:b69174ab8105f4cd-0}{%
\isakeywordONE{setup}\isamarkupfalse%
\ {\Cartouche{Hybrids-Paper-Statements:setup:b69174ab8105f4cd}{0}{0}}%
\endisatagML
{\isafoldML}%
\isadelimML%
}%
\SNIP{Hybrids-Paper-Statements:context:sri-host0+1-0}{%
\isakeywordONE{context}\isamarkupfalse%
\ sri{\isacharunderscore}{\kern0pt}host{\isadigit{0}}%
}%
\SNIP{Hybrids-Paper-Statements:thm:sri-ir-I+1-0}{%
\isakeywordONE{thm}\isamarkupfalse%
\ sri{\isacharunderscore}{\kern0pt}ir{\isacharunderscore}{\kern0pt}I%
\isanewline%
}%
\SNIP{Hybrids-Paper-Statements:thm:sri-ir-I+1-1}{%
\isa{{\isasymlbrakk}\isaconst{sri{\isacharunderscore}{\kern0pt}host{\isadigit{0}}}\ \isavar{slt}\ \isavar{sR}\ \isavar{E}\ \isavar{ar}\ \isavar{lv}\ \isavar{ante}\ \isavar{X}{\isacharsemicolon}{\kern0pt}\ \isavar{k}\ {\isasymin}\ \isavar{E}{\isacharsemicolon}{\kern0pt}\ \isaconst{length}\ \isavar{ts}\ {\isacharequal}{\kern0pt}\ \isavar{ar}\ \isavar{k}{\isacharsemicolon}{\kern0pt}\ {\isasymforall}\isabound{t}{\isasymin}\isaconst{set}\ \isavar{ts}{\isachardot}{\kern0pt}\ \isaconst{prf{\isacharunderscore}{\kern0pt}derives{\isachardot}{\kern0pt}entails}\ {\isacharparenleft}{\kern0pt}\isaconst{sri{\isacharunderscore}{\kern0pt}host{\isachardot}{\kern0pt}sri{\isacharunderscore}{\kern0pt}derives}\ \isavar{E}\ \isavar{ar}\ \isavar{ante}\ \isavar{X}\ {\isacharparenleft}{\kern0pt}{\isasymlambda}{\isacharunderscore}{\kern0pt}\ {\isacharunderscore}{\kern0pt}{\isachardot}{\kern0pt}\ {\isacharbrackleft}{\kern0pt}{\isacharbrackright}{\kern0pt}{\isacharparenright}{\kern0pt}{\isacharparenright}{\kern0pt}\ \isavar{{\isasymGamma}}\ {\isacharparenleft}{\kern0pt}\isabound{t}\ \isactrlbold N{\isacharparenright}{\kern0pt}{\isacharsemicolon}{\kern0pt}\ \isaconst{prf{\isacharunderscore}{\kern0pt}derives{\isachardot}{\kern0pt}entails}\ {\isacharparenleft}{\kern0pt}\isaconst{sri{\isacharunderscore}{\kern0pt}host{\isachardot}{\kern0pt}sri{\isacharunderscore}{\kern0pt}derives}\ \isavar{E}\ \isavar{ar}\ \isavar{ante}\ \isavar{X}\ {\isacharparenleft}{\kern0pt}{\isasymlambda}{\isacharunderscore}{\kern0pt}\ {\isacharunderscore}{\kern0pt}{\isachardot}{\kern0pt}\ {\isacharbrackleft}{\kern0pt}{\isacharbrackright}{\kern0pt}{\isacharparenright}{\kern0pt}{\isacharparenright}{\kern0pt}\ {\isacharparenleft}{\kern0pt}\isavar{ante}\ \isavar{k}\ \isavar{ts}\ {\isasymtriangleright}\ \isavar{{\isasymGamma}}{\isacharparenright}{\kern0pt}\ \isavar{b}{\isasymrbrakk}\ {\isasymLongrightarrow}\ \isaconst{prf{\isacharunderscore}{\kern0pt}derives{\isachardot}{\kern0pt}entails}\ {\isacharparenleft}{\kern0pt}\isaconst{sri{\isacharunderscore}{\kern0pt}host{\isachardot}{\kern0pt}sri{\isacharunderscore}{\kern0pt}derives}\ \isavar{E}\ \isavar{ar}\ \isavar{ante}\ \isavar{X}\ {\isacharparenleft}{\kern0pt}{\isasymlambda}{\isacharunderscore}{\kern0pt}\ {\isacharunderscore}{\kern0pt}{\isachardot}{\kern0pt}\ {\isacharbrackleft}{\kern0pt}{\isacharbrackright}{\kern0pt}{\isacharparenright}{\kern0pt}{\isacharparenright}{\kern0pt}\ \isavar{{\isasymGamma}}\ {\isacharparenleft}{\kern0pt}\isaconst{sri{\isacharunderscore}{\kern0pt}F}\ \isavar{k}\ \isavar{ts}\ \isavar{b}{\isacharparenright}{\kern0pt}}%
}%
\SNIP{Hybrids-Paper-Statements:thm:sri-complete-open+1-0}{%
\isakeywordONE{thm}\isamarkupfalse%
\ sri{\isacharunderscore}{\kern0pt}complete{\isacharunderscore}{\kern0pt}open%
\isanewline%
}%
\SNIP{Hybrids-Paper-Statements:thm:sri-complete-open+1-1}{%
\isa{{\isasymlbrakk}\isaconst{sri{\isacharunderscore}{\kern0pt}host{\isadigit{0}}}\ \isavar{slt}\ \isavar{sR}\ \isavar{E}\ \isavar{ar}\ \isavar{lv}\ \isavar{ante}\ \isavar{X}{\isacharsemicolon}{\kern0pt}\ \isaconst{wftx}\ \isavar{E}\ \isavar{c}{\isacharsemicolon}{\kern0pt}\ \isaconst{sri{\isacharunderscore}{\kern0pt}host{\isachardot}{\kern0pt}rko}\ \isavar{E}\ \isavar{ar}\ \isavar{lv}\ \isavar{ante}\ \isavar{X}\ {\isacharparenleft}{\kern0pt}{\isasymlambda}{\isacharunderscore}{\kern0pt}\ {\isacharunderscore}{\kern0pt}{\isachardot}{\kern0pt}\ {\isacharbrackleft}{\kern0pt}{\isacharbrackright}{\kern0pt}{\isacharparenright}{\kern0pt}\ \isavar{L}\ \isavar{Kp}\ \isavar{s}\ \isavar{c}\ {\isasymlbrace}\isaconst{True}{\isasymrbrace}{\isasymrbrakk}\ {\isasymLongrightarrow}\ \isaconst{prf{\isacharunderscore}{\kern0pt}derives{\isachardot}{\kern0pt}entails}\ {\isacharparenleft}{\kern0pt}\isaconst{sri{\isacharunderscore}{\kern0pt}host{\isachardot}{\kern0pt}sri{\isacharunderscore}{\kern0pt}derives}\ \isavar{E}\ \isavar{ar}\ \isavar{ante}\ \isavar{X}\ {\isacharparenleft}{\kern0pt}{\isasymlambda}{\isacharunderscore}{\kern0pt}\ {\isacharunderscore}{\kern0pt}{\isachardot}{\kern0pt}\ {\isacharbrackleft}{\kern0pt}{\isacharbrackright}{\kern0pt}{\isacharparenright}{\kern0pt}{\isacharparenright}{\kern0pt}\ {\isasymemptyset}\ \isavar{c}}%
}%
\SNIP{Hybrids-Paper-Statements:context:sri-host+1-0}{%
\isakeywordONE{context}\isamarkupfalse%
\ sri{\isacharunderscore}{\kern0pt}host%
}%
\SNIP{Hybrids-Paper-Statements:thm:sri-ir-E+1-0}{%
\isakeywordONE{thm}\isamarkupfalse%
\ sri{\isacharunderscore}{\kern0pt}ir{\isacharunderscore}{\kern0pt}E%
\isanewline%
}%
\SNIP{Hybrids-Paper-Statements:thm:sri-ir-E+1-1}{%
\isa{{\isasymlbrakk}\isaconst{sri{\isacharunderscore}{\kern0pt}host}\ \isavar{slt}\ \isavar{sR}\ \isavar{E}\ \isavar{ar}\ \isavar{lv}\ \isavar{ante}\ \isavar{X}{\isacharsemicolon}{\kern0pt}\ \isavar{k}\ {\isasymin}\ \isavar{E}{\isacharsemicolon}{\kern0pt}\ \isaconst{length}\ \isavar{ts}\ {\isacharequal}{\kern0pt}\ \isavar{ar}\ \isavar{k}{\isacharsemicolon}{\kern0pt}\ \isaconst{prf{\isacharunderscore}{\kern0pt}derives{\isachardot}{\kern0pt}entails}\ {\isacharparenleft}{\kern0pt}\isaconst{sri{\isacharunderscore}{\kern0pt}host{\isachardot}{\kern0pt}sri{\isacharunderscore}{\kern0pt}derives}\ \isavar{E}\ \isavar{ar}\ \isavar{ante}\ \isavar{X}\ \isavar{bnd}{\isacharparenright}{\kern0pt}\ \isavar{{\isasymGamma}}\ {\isacharparenleft}{\kern0pt}\isaconst{sri{\isacharunderscore}{\kern0pt}F}\ \isavar{k}\ \isavar{ts}\ \isavar{b}{\isacharparenright}{\kern0pt}{\isacharsemicolon}{\kern0pt}\ \isaconst{prf{\isacharunderscore}{\kern0pt}derives{\isachardot}{\kern0pt}entails}\ {\isacharparenleft}{\kern0pt}\isaconst{sri{\isacharunderscore}{\kern0pt}host{\isachardot}{\kern0pt}sri{\isacharunderscore}{\kern0pt}derives}\ \isavar{E}\ \isavar{ar}\ \isavar{ante}\ \isavar{X}\ \isavar{bnd}{\isacharparenright}{\kern0pt}\ \isavar{{\isasymGamma}}\ {\isacharparenleft}{\kern0pt}\isavar{ante}\ \isavar{k}\ \isavar{ts}{\isacharparenright}{\kern0pt}{\isasymrbrakk}\ {\isasymLongrightarrow}\ \isaconst{prf{\isacharunderscore}{\kern0pt}derives{\isachardot}{\kern0pt}entails}\ {\isacharparenleft}{\kern0pt}\isaconst{sri{\isacharunderscore}{\kern0pt}host{\isachardot}{\kern0pt}sri{\isacharunderscore}{\kern0pt}derives}\ \isavar{E}\ \isavar{ar}\ \isavar{ante}\ \isavar{X}\ \isavar{bnd}{\isacharparenright}{\kern0pt}\ \isavar{{\isasymGamma}}\ \isavar{b}}%
}%
\SNIP{Hybrids-Paper-Statements:thm:sri-clause-I+1-0}{%
\isakeywordONE{thm}\isamarkupfalse%
\ sri{\isacharunderscore}{\kern0pt}clause{\isacharunderscore}{\kern0pt}I%
\isanewline%
}%
\SNIP{Hybrids-Paper-Statements:thm:sri-clause-I+1-1}{%
\isa{{\isasymlbrakk}\isaconst{sri{\isacharunderscore}{\kern0pt}host}\ \isavar{slt}\ \isavar{sR}\ \isavar{E}\ \isavar{ar}\ \isavar{lv}\ \isavar{ante}\ \isavar{X}{\isacharsemicolon}{\kern0pt}\ \isavar{k}\ {\isasymin}\ \isavar{E}{\isacharsemicolon}{\kern0pt}\ \isavar{Kp}\ \isavar{k}{\isacharsemicolon}{\kern0pt}\ \isaconst{length}\ \isavar{ts}\ {\isacharequal}{\kern0pt}\ \isavar{ar}\ \isavar{k}{\isacharsemicolon}{\kern0pt}\ \isaconst{list{\isacharunderscore}{\kern0pt}all{\isadigit{2}}}\ {\isacharparenleft}{\kern0pt}{\isasymlambda}\isabound{t}\ \isabound{n}{\isachardot}{\kern0pt}\ {\isasymexists}\isabound{s}{\isachardot}{\kern0pt}\ \isaconst{sri{\isacharunderscore}{\kern0pt}host{\isachardot}{\kern0pt}rko}\ \isavar{E}\ \isavar{ar}\ \isavar{lv}\ \isavar{ante}\ \isavar{X}\ \isavar{bnd}\ \isavar{L}\ \isavar{Kp}\ \isabound{s}\ \isabound{t}\ \isabound{n}{\isacharparenright}{\kern0pt}\ \isavar{ts}\ \isavar{ns}{\isacharsemicolon}{\kern0pt}\ \isaconst{prf{\isacharunderscore}{\kern0pt}derives{\isachardot}{\kern0pt}entails}\ {\isacharparenleft}{\kern0pt}\isaconst{sri{\isacharunderscore}{\kern0pt}host{\isachardot}{\kern0pt}sri{\isacharunderscore}{\kern0pt}derives}\ \isavar{E}\ \isavar{ar}\ \isavar{ante}\ \isavar{X}\ \isavar{bnd}{\isacharparenright}{\kern0pt}\ {\isacharbraceleft}{\kern0pt}{\isacharbar}{\kern0pt}\isavar{ante}\ \isavar{k}\ {\isacharparenleft}{\kern0pt}\isaconst{map}\ \isaconst{trm{\isacharunderscore}{\kern0pt}num}\ \isavar{ns}{\isacharparenright}{\kern0pt}{\isacharbar}{\kern0pt}{\isacharbraceright}{\kern0pt}\ \isavar{b}{\isacharsemicolon}{\kern0pt}\ \isavar{L}\ {\isacharparenleft}{\kern0pt}\isavar{lv}\ \isavar{k}{\isacharparenright}{\kern0pt}\ {\isacharparenleft}{\kern0pt}\isavar{ante}\ \isavar{k}\ {\isacharparenleft}{\kern0pt}\isaconst{map}\ \isaconst{trm{\isacharunderscore}{\kern0pt}num}\ \isavar{ns}{\isacharparenright}{\kern0pt}{\isacharparenright}{\kern0pt}\ {\isasymlongrightarrow}\ {\isacharparenleft}{\kern0pt}{\isasymexists}\isabound{s}{\isachardot}{\kern0pt}\ \isaconst{sri{\isacharunderscore}{\kern0pt}host{\isachardot}{\kern0pt}rko}\ \isavar{E}\ \isavar{ar}\ \isavar{lv}\ \isavar{ante}\ \isavar{X}\ \isavar{bnd}\ \isavar{L}\ \isavar{Kp}\ \isabound{s}\ \isavar{b}\ {\isasymlbrace}\isaconst{True}{\isasymrbrace}{\isacharparenright}{\kern0pt}{\isasymrbrakk}\ {\isasymLongrightarrow}\ {\isasymexists}\isabound{s}{\isachardot}{\kern0pt}\ \isaconst{sri{\isacharunderscore}{\kern0pt}host{\isachardot}{\kern0pt}rko}\ \isavar{E}\ \isavar{ar}\ \isavar{lv}\ \isavar{ante}\ \isavar{X}\ \isavar{bnd}\ \isavar{L}\ \isavar{Kp}\ \isabound{s}\ {\isacharparenleft}{\kern0pt}\isaconst{sri{\isacharunderscore}{\kern0pt}F}\ \isavar{k}\ \isavar{ts}\ \isavar{b}{\isacharparenright}{\kern0pt}\ {\isasymlbrace}\isaconst{True}{\isasymrbrace}}%
}%
\SNIP{Hybrids-Paper-Statements:thm:sri-clause-E+1-0}{%
\isakeywordONE{thm}\isamarkupfalse%
\ sri{\isacharunderscore}{\kern0pt}clause{\isacharunderscore}{\kern0pt}E%
\isanewline%
}%
\SNIP{Hybrids-Paper-Statements:thm:sri-clause-E+1-1}{%
\isa{{\isasymlbrakk}\isaconst{sri{\isacharunderscore}{\kern0pt}host}\ \isavar{slt}\ \isavar{sR}\ \isavar{E}\ \isavar{ar}\ \isavar{lv}\ \isavar{ante}\ \isavar{X}{\isacharsemicolon}{\kern0pt}\ \isavar{k}\ {\isasymin}\ \isavar{E}{\isacharsemicolon}{\kern0pt}\ \isaconst{sri{\isacharunderscore}{\kern0pt}host{\isachardot}{\kern0pt}rko}\ \isavar{E}\ \isavar{ar}\ \isavar{lv}\ \isavar{ante}\ \isavar{X}\ \isavar{bnd}\ \isavar{L}\ \isavar{Kp}\ \isavar{s}\ {\isacharparenleft}{\kern0pt}\isaconst{sri{\isacharunderscore}{\kern0pt}F}\ \isavar{k}\ \isavar{ts}\ \isavar{b}{\isacharparenright}{\kern0pt}\ {\isasymlbrace}\isaconst{True}{\isasymrbrace}{\isasymrbrakk}\ {\isasymLongrightarrow}\ {\isasymexists}\isabound{ns}{\isachardot}{\kern0pt}\ \isaconst{length}\ \isavar{ts}\ {\isacharequal}{\kern0pt}\ \isavar{ar}\ \isavar{k}\ {\isasymand}\ \isaconst{list{\isacharunderscore}{\kern0pt}all{\isadigit{2}}}\ {\isacharparenleft}{\kern0pt}{\isasymlambda}\isabound{t}\ \isabound{n}{\isachardot}{\kern0pt}\ {\isasymexists}\isabound{s}{\isachardot}{\kern0pt}\ \isaconst{sri{\isacharunderscore}{\kern0pt}host{\isachardot}{\kern0pt}rko}\ \isavar{E}\ \isavar{ar}\ \isavar{lv}\ \isavar{ante}\ \isavar{X}\ \isavar{bnd}\ \isavar{L}\ \isavar{Kp}\ \isabound{s}\ \isabound{t}\ \isabound{n}{\isacharparenright}{\kern0pt}\ \isavar{ts}\ \isabound{ns}\ {\isasymand}\ \isaconst{prf{\isacharunderscore}{\kern0pt}derives{\isachardot}{\kern0pt}entails}\ {\isacharparenleft}{\kern0pt}\isaconst{sri{\isacharunderscore}{\kern0pt}host{\isachardot}{\kern0pt}sri{\isacharunderscore}{\kern0pt}derives}\ \isavar{E}\ \isavar{ar}\ \isavar{ante}\ \isavar{X}\ \isavar{bnd}{\isacharparenright}{\kern0pt}\ {\isacharbraceleft}{\kern0pt}{\isacharbar}{\kern0pt}\isavar{ante}\ \isavar{k}\ {\isacharparenleft}{\kern0pt}\isaconst{map}\ \isaconst{trm{\isacharunderscore}{\kern0pt}num}\ \isabound{ns}{\isacharparenright}{\kern0pt}{\isacharbar}{\kern0pt}{\isacharbraceright}{\kern0pt}\ \isavar{b}\ {\isasymand}\ {\isacharparenleft}{\kern0pt}\isavar{L}\ {\isacharparenleft}{\kern0pt}\isavar{lv}\ \isavar{k}{\isacharparenright}{\kern0pt}\ {\isacharparenleft}{\kern0pt}\isavar{ante}\ \isavar{k}\ {\isacharparenleft}{\kern0pt}\isaconst{map}\ \isaconst{trm{\isacharunderscore}{\kern0pt}num}\ \isabound{ns}{\isacharparenright}{\kern0pt}{\isacharparenright}{\kern0pt}\ {\isasymlongrightarrow}\ {\isacharparenleft}{\kern0pt}{\isasymexists}\isabound{s}{\isachardot}{\kern0pt}\ \isaconst{sri{\isacharunderscore}{\kern0pt}host{\isachardot}{\kern0pt}rko}\ \isavar{E}\ \isavar{ar}\ \isavar{lv}\ \isavar{ante}\ \isavar{X}\ \isavar{bnd}\ \isavar{L}\ \isavar{Kp}\ \isabound{s}\ \isavar{b}\ {\isasymlbrace}\isaconst{True}{\isasymrbrace}{\isacharparenright}{\kern0pt}{\isacharparenright}{\kern0pt}}%
}%
\SNIP{Hybrids-Paper-Statements:thm:sri-L-def+1-0}{%
\isakeywordONE{thm}\isamarkupfalse%
\ sri{\isacharunderscore}{\kern0pt}L{\isacharunderscore}{\kern0pt}def%
\isanewline%
}%
\SNIP{Hybrids-Paper-Statements:thm:sri-L-def+1-1}{%
\isa{\isaconst{sri{\isacharunderscore}{\kern0pt}host}\ \isavar{slt}\ \isavar{sR}\ \isavar{E}\ \isavar{ar}\ \isavar{lv}\ \isavar{ante}\ \isavar{X}\ {\isasymLongrightarrow}\ \isaconst{sri{\isacharunderscore}{\kern0pt}host{\isachardot}{\kern0pt}sri{\isacharunderscore}{\kern0pt}L}\ \isavar{slt}\ \isavar{E}\ \isavar{ar}\ \isavar{lv}\ \isavar{ante}\ \isavar{X}\ \isavar{bnd}\ \isavar{r}\ \isavar{{\isasympsi}}\ {\isasymequiv}\ \isaconst{sri{\isacharunderscore}{\kern0pt}host{\isachardot}{\kern0pt}sri{\isacharunderscore}{\kern0pt}T}\ \isavar{slt}\ \isavar{E}\ \isavar{ar}\ \isavar{lv}\ \isavar{ante}\ \isavar{X}\ \isavar{bnd}\ {\isacharparenleft}{\kern0pt}\isavar{r}{\isacharcomma}{\kern0pt}\ \isaconst{sri{\isacharunderscore}{\kern0pt}host{\isachardot}{\kern0pt}sri{\isacharunderscore}{\kern0pt}lev}\ \isavar{slt}\ \isavar{E}\ \isavar{ar}\ \isavar{lv}\ \isavar{ante}\ \isavar{r}\ \isavar{{\isasympsi}}{\isacharparenright}{\kern0pt}\ \isavar{{\isasympsi}}}%
}%
\SNIP{Hybrids-Paper-Statements:thm:sri-cfix-no-value+1-0}{%
\isakeywordONE{thm}\isamarkupfalse%
\ sri{\isacharunderscore}{\kern0pt}cfix{\isacharunderscore}{\kern0pt}no{\isacharunderscore}{\kern0pt}value%
\isanewline%
}%
\SNIP{Hybrids-Paper-Statements:thm:sri-cfix-no-value+1-1}{%
\isa{{\isasymlbrakk}\isaconst{sri{\isacharunderscore}{\kern0pt}host}\ \isavar{slt}\ \isavar{sR}\ \isavar{E}\ \isavar{ar}\ \isavar{lv}\ \isavar{ante}\ \isavar{X}{\isacharsemicolon}{\kern0pt}\ \isavar{k}\ {\isasymin}\ \isavar{E}{\isacharsemicolon}{\kern0pt}\ \isavar{ar}\ \isavar{k}\ {\isacharequal}{\kern0pt}\ {\isadigit{1}}{\isasymrbrakk}\ {\isasymLongrightarrow}\ {\isasymnot}\ \isaconst{sri{\isacharunderscore}{\kern0pt}host{\isachardot}{\kern0pt}rko}\ \isavar{E}\ \isavar{ar}\ \isavar{lv}\ \isavar{ante}\ \isavar{X}\ \isavar{bnd}\ \isavar{L}\ \isavar{Kp}\ \isavar{s}\ {\isacharparenleft}{\kern0pt}\isaconst{sri{\isacharunderscore}{\kern0pt}cfix}\ \isavar{k}{\isacharparenright}{\kern0pt}\ \isavar{r}}%
}%
\SNIP{Hybrids-Paper-Statements:thm:sri-sv-def+1-0}{%
\isakeywordONE{thm}\isamarkupfalse%
\ sri{\isacharunderscore}{\kern0pt}sv{\isacharunderscore}{\kern0pt}def%
\isanewline%
}%
\SNIP{Hybrids-Paper-Statements:thm:sri-sv-def+1-1}{%
\isa{\isaconst{sri{\isacharunderscore}{\kern0pt}host}\ \isavar{slt}\ \isavar{sR}\ \isavar{E}\ \isavar{ar}\ \isavar{lv}\ \isavar{ante}\ \isavar{X}\ {\isasymLongrightarrow}\ \isaconst{sri{\isacharunderscore}{\kern0pt}host{\isachardot}{\kern0pt}sri{\isacharunderscore}{\kern0pt}sv}\ \isavar{ar}\ \isavar{k}\ \isavar{ns}\ {\isacharequal}{\kern0pt}\ {\isacharparenleft}{\kern0pt}if\ {\isadigit{0}}\ {\isacharless}{\kern0pt}\ \isavar{ar}\ \isavar{k}\ then\ \isaconst{hd}\ \isavar{ns}\ else\ {\isadigit{0}}{\isacharparenright}{\kern0pt}}%
}%
\SNIP{Hybrids-Paper-Statements:thm:sri-ante-gd+1-0}{%
\isakeywordONE{thm}\isamarkupfalse%
\ sri{\isacharunderscore}{\kern0pt}ante{\isacharunderscore}{\kern0pt}gd%
\isanewline%
}%
\SNIP{Hybrids-Paper-Statements:thm:sri-ante-gd+1-1}{%
\isa{{\isasymlbrakk}\isaconst{sri{\isacharunderscore}{\kern0pt}host}\ \isavar{slt}\ \isavar{sR}\ \isavar{E}\ \isavar{ar}\ \isavar{lv}\ \isavar{ante}\ \isavar{X}{\isacharsemicolon}{\kern0pt}\ \isavar{k}\ {\isasymin}\ \isavar{E}{\isacharsemicolon}{\kern0pt}\ \isaconst{length}\ \isavar{ns}\ {\isacharequal}{\kern0pt}\ \isavar{ar}\ \isavar{k}{\isasymrbrakk}\ {\isasymLongrightarrow}\ \isaconst{sri{\isacharunderscore}{\kern0pt}gd}\ \isavar{slt}\ \isavar{sR}\ \isavar{E}\ \isavar{lv}\ \isavar{ar}\ {\isacharparenleft}{\kern0pt}\isavar{lv}\ \isavar{k}{\isacharparenright}{\kern0pt}\ {\isacharparenleft}{\kern0pt}\isaconst{sri{\isacharunderscore}{\kern0pt}host{\isachardot}{\kern0pt}sri{\isacharunderscore}{\kern0pt}sv}\ \isavar{ar}\ \isavar{k}\ \isavar{ns}{\isacharparenright}{\kern0pt}\ {\isacharbraceleft}{\kern0pt}{\isacharbraceright}{\kern0pt}\ {\isacharbraceleft}{\kern0pt}{\isacharbraceright}{\kern0pt}\ {\isacharparenleft}{\kern0pt}\isavar{ante}\ \isavar{k}\ {\isacharparenleft}{\kern0pt}\isaconst{map}\ \isaconst{trm{\isacharunderscore}{\kern0pt}num}\ \isavar{ns}{\isacharparenright}{\kern0pt}{\isacharparenright}{\kern0pt}}%
}%
\SNIP{Hybrids-Paper-Statements:thm:sri-lev-def+1-0}{%
\isakeywordONE{thm}\isamarkupfalse%
\ sri{\isacharunderscore}{\kern0pt}lev{\isacharunderscore}{\kern0pt}def%
\isanewline%
}%
\SNIP{Hybrids-Paper-Statements:thm:sri-lev-def+1-1}{%
\isa{\isaconst{sri{\isacharunderscore}{\kern0pt}host}\ \isavar{slt}\ \isavar{sR}\ \isavar{E}\ \isavar{ar}\ \isavar{lv}\ \isavar{ante}\ \isavar{X}\ {\isasymLongrightarrow}\ \isaconst{sri{\isacharunderscore}{\kern0pt}host{\isachardot}{\kern0pt}sri{\isacharunderscore}{\kern0pt}lev}\ \isavar{slt}\ \isavar{E}\ \isavar{ar}\ \isavar{lv}\ \isavar{ante}\ \isavar{r}\ \isavar{{\isasympsi}}\ {\isacharequal}{\kern0pt}\ {\isacharparenleft}{\kern0pt}if\ \isaconst{sri{\isacharunderscore}{\kern0pt}host{\isachardot}{\kern0pt}sri{\isacharunderscore}{\kern0pt}mins}\ \isavar{slt}\ \isavar{E}\ \isavar{ar}\ \isavar{lv}\ \isavar{ante}\ \isavar{r}\ \isavar{{\isasympsi}}\ {\isasymnoteq}\ {\isacharbraceleft}{\kern0pt}{\isacharbraceright}{\kern0pt}\ then\ LEAST\ \isabound{n}{\isachardot}{\kern0pt}\ \isabound{n}\ {\isasymin}\ \isaconst{sri{\isacharunderscore}{\kern0pt}host{\isachardot}{\kern0pt}sri{\isacharunderscore}{\kern0pt}mins}\ \isavar{slt}\ \isavar{E}\ \isavar{ar}\ \isavar{lv}\ \isavar{ante}\ \isavar{r}\ \isavar{{\isasympsi}}\ else\ if\ \isaconst{sri{\isacharunderscore}{\kern0pt}host{\isachardot}{\kern0pt}sri{\isacharunderscore}{\kern0pt}slots}\ \isavar{E}\ \isavar{ar}\ \isavar{lv}\ \isavar{ante}\ \isavar{r}\ \isavar{{\isasympsi}}\ {\isasymnoteq}\ {\isacharbraceleft}{\kern0pt}{\isacharbraceright}{\kern0pt}\ then\ LEAST\ \isabound{n}{\isachardot}{\kern0pt}\ \isabound{n}\ {\isasymin}\ \isaconst{sri{\isacharunderscore}{\kern0pt}host{\isachardot}{\kern0pt}sri{\isacharunderscore}{\kern0pt}slots}\ \isavar{E}\ \isavar{ar}\ \isavar{lv}\ \isavar{ante}\ \isavar{r}\ \isavar{{\isasympsi}}\ else\ {\isadigit{0}}{\isacharparenright}{\kern0pt}}%
}%
\SNIP{Hybrids-Paper-Statements:thm:sri-T-unf+1-0}{%
\isakeywordONE{thm}\isamarkupfalse%
\ sri{\isacharunderscore}{\kern0pt}T{\isacharunderscore}{\kern0pt}unf%
\isanewline%
}%
\SNIP{Hybrids-Paper-Statements:thm:sri-T-unf+1-1}{%
\isa{\isaconst{sri{\isacharunderscore}{\kern0pt}host}\ \isavar{slt}\ \isavar{sR}\ \isavar{E}\ \isavar{ar}\ \isavar{lv}\ \isavar{ante}\ \isavar{X}\ {\isasymLongrightarrow}\ \isaconst{sri{\isacharunderscore}{\kern0pt}host{\isachardot}{\kern0pt}sri{\isacharunderscore}{\kern0pt}T}\ \isavar{slt}\ \isavar{E}\ \isavar{ar}\ \isavar{lv}\ \isavar{ante}\ \isavar{X}\ \isavar{bnd}\ \isavar{lam}\ \isavar{{\isasympsi}}\ {\isacharequal}{\kern0pt}\ {\isacharparenleft}{\kern0pt}{\isasymexists}\isabound{s}{\isachardot}{\kern0pt}\ \isaconst{sri{\isacharunderscore}{\kern0pt}host{\isachardot}{\kern0pt}rko}\ \isavar{E}\ \isavar{ar}\ \isavar{lv}\ \isavar{ante}\ \isavar{X}\ \isavar{bnd}\ {\isacharparenleft}{\kern0pt}\isaconst{sri{\isacharunderscore}{\kern0pt}host{\isachardot}{\kern0pt}sri{\isacharunderscore}{\kern0pt}Lat}\ \isavar{slt}\ \isavar{E}\ \isavar{ar}\ \isavar{lv}\ \isavar{ante}\ \isavar{X}\ \isavar{bnd}\ \isavar{lam}{\isacharparenright}{\kern0pt}\ {\isacharparenleft}{\kern0pt}{\isasymlambda}\isabound{j}{\isachardot}{\kern0pt}\ \isavar{lv}\ \isabound{j}\ {\isasymle}\ \isaconst{fst}\ \isavar{lam}{\isacharparenright}{\kern0pt}\ \isabound{s}\ \isavar{{\isasympsi}}\ {\isasymlbrace}\isaconst{True}{\isasymrbrace}{\isacharparenright}{\kern0pt}}%
}%
\SNIP{Hybrids-Paper-Statements:thm:sri-LO-def+1-0}{%
\isakeywordONE{thm}\isamarkupfalse%
\ sri{\isacharunderscore}{\kern0pt}LO{\isacharunderscore}{\kern0pt}def%
\isanewline%
}%
\SNIP{Hybrids-Paper-Statements:thm:sri-LO-def+1-1}{%
\isa{\isaconst{sri{\isacharunderscore}{\kern0pt}host}\ \isavar{slt}\ \isavar{sR}\ \isavar{E}\ \isavar{ar}\ \isavar{lv}\ \isavar{ante}\ \isavar{X}\ {\isasymLongrightarrow}\ \isaconst{sri{\isacharunderscore}{\kern0pt}host{\isachardot}{\kern0pt}sri{\isacharunderscore}{\kern0pt}LO}\ \isavar{E}\ \isavar{ar}\ \isavar{lv}\ \isavar{ante}\ \isavar{X}\ \isavar{bnd}\ \isavar{l}\ {\isasymequiv}\ \isaconst{sri{\isacharunderscore}{\kern0pt}host{\isachardot}{\kern0pt}sri{\isacharunderscore}{\kern0pt}TfO}\ \isavar{E}\ \isavar{ar}\ \isavar{lv}\ \isavar{ante}\ \isavar{X}\ \isavar{bnd}\ {\isacharparenleft}{\kern0pt}\isaconst{Suc}\ \isavar{l}{\isacharparenright}{\kern0pt}\ \isavar{l}}%
}%
\SNIP{Hybrids-Paper-Statements:thm:sri-slots-def+1-0}{%
\isakeywordONE{thm}\isamarkupfalse%
\ sri{\isacharunderscore}{\kern0pt}slots{\isacharunderscore}{\kern0pt}def%
\isanewline%
}%
\SNIP{Hybrids-Paper-Statements:thm:sri-slots-def+1-1}{%
\isa{\isaconst{sri{\isacharunderscore}{\kern0pt}host}\ \isavar{slt}\ \isavar{sR}\ \isavar{E}\ \isavar{ar}\ \isavar{lv}\ \isavar{ante}\ \isavar{X}\ {\isasymLongrightarrow}\ \isaconst{sri{\isacharunderscore}{\kern0pt}host{\isachardot}{\kern0pt}sri{\isacharunderscore}{\kern0pt}slots}\ \isavar{E}\ \isavar{ar}\ \isavar{lv}\ \isavar{ante}\ \isavar{r}\ \isavar{{\isasympsi}}\ {\isacharequal}{\kern0pt}\ {\isacharbraceleft}{\kern0pt}\isabound{n}{\isachardot}{\kern0pt}\ {\isasymexists}\isabound{k}\ \isabound{ns}{\isachardot}{\kern0pt}\ \isaconst{sri{\isacharunderscore}{\kern0pt}host{\isachardot}{\kern0pt}sri{\isacharunderscore}{\kern0pt}node}\ \isavar{E}\ \isavar{ar}\ \isavar{lv}\ \isavar{ante}\ \isavar{r}\ \isavar{{\isasympsi}}\ \isabound{k}\ \isabound{ns}\ {\isasymand}\ \isaconst{sri{\isacharunderscore}{\kern0pt}host{\isachardot}{\kern0pt}sri{\isacharunderscore}{\kern0pt}sv}\ \isavar{ar}\ \isabound{k}\ \isabound{ns}\ {\isacharequal}{\kern0pt}\ \isabound{n}{\isacharbraceright}{\kern0pt}}%
}%
\SNIP{Hybrids-Paper-Statements:thm:sri-mins-def+1-0}{%
\isakeywordONE{thm}\isamarkupfalse%
\ sri{\isacharunderscore}{\kern0pt}mins{\isacharunderscore}{\kern0pt}def%
\isanewline%
}%
\SNIP{Hybrids-Paper-Statements:thm:sri-mins-def+1-1}{%
\isa{\isaconst{sri{\isacharunderscore}{\kern0pt}host}\ \isavar{slt}\ \isavar{sR}\ \isavar{E}\ \isavar{ar}\ \isavar{lv}\ \isavar{ante}\ \isavar{X}\ {\isasymLongrightarrow}\ \isaconst{sri{\isacharunderscore}{\kern0pt}host{\isachardot}{\kern0pt}sri{\isacharunderscore}{\kern0pt}mins}\ \isavar{slt}\ \isavar{E}\ \isavar{ar}\ \isavar{lv}\ \isavar{ante}\ \isavar{r}\ \isavar{{\isasympsi}}\ {\isacharequal}{\kern0pt}\ {\isacharbraceleft}{\kern0pt}\isabound{n}\ {\isasymin}\ \isaconst{sri{\isacharunderscore}{\kern0pt}host{\isachardot}{\kern0pt}sri{\isacharunderscore}{\kern0pt}slots}\ \isavar{E}\ \isavar{ar}\ \isavar{lv}\ \isavar{ante}\ \isavar{r}\ \isavar{{\isasympsi}}{\isachardot}{\kern0pt}\ {\isasymforall}\isabound{m}{\isasymin}\isaconst{sri{\isacharunderscore}{\kern0pt}host{\isachardot}{\kern0pt}sri{\isacharunderscore}{\kern0pt}slots}\ \isavar{E}\ \isavar{ar}\ \isavar{lv}\ \isavar{ante}\ \isavar{r}\ \isavar{{\isasympsi}}{\isachardot}{\kern0pt}\ {\isasymnot}\ \isavar{slt}\ \isavar{r}\ \isabound{m}\ \isabound{n}{\isacharbraceright}{\kern0pt}}%
}%
\SNIP{Hybrids-Paper-Statements:thm:sri-lev-min+1-0}{%
\isakeywordONE{thm}\isamarkupfalse%
\ sri{\isacharunderscore}{\kern0pt}lev{\isacharunderscore}{\kern0pt}min%
\isanewline%
}%
\SNIP{Hybrids-Paper-Statements:thm:sri-lev-min+1-1}{%
\isa{{\isasymlbrakk}\isaconst{sri{\isacharunderscore}{\kern0pt}host}\ \isavar{slt}\ \isavar{sR}\ \isavar{E}\ \isavar{ar}\ \isavar{lv}\ \isavar{ante}\ \isavar{X}{\isacharsemicolon}{\kern0pt}\ \isaconst{sri{\isacharunderscore}{\kern0pt}host{\isachardot}{\kern0pt}sri{\isacharunderscore}{\kern0pt}node}\ \isavar{E}\ \isavar{ar}\ \isavar{lv}\ \isavar{ante}\ \isavar{r}\ \isavar{{\isasympsi}}\ \isavar{k}\ \isavar{ns}{\isacharsemicolon}{\kern0pt}\ \isaconst{sri{\isacharunderscore}{\kern0pt}host{\isachardot}{\kern0pt}sri{\isacharunderscore}{\kern0pt}sv}\ \isavar{ar}\ \isavar{k}\ \isavar{ns}\ {\isasymin}\ \isaconst{sri{\isacharunderscore}{\kern0pt}ord{\isachardot}{\kern0pt}sri{\isacharunderscore}{\kern0pt}accs}\ \isavar{slt}\ \isavar{r}{\isacharsemicolon}{\kern0pt}\ \isavar{m}\ {\isasymin}\ \isaconst{sri{\isacharunderscore}{\kern0pt}host{\isachardot}{\kern0pt}sri{\isacharunderscore}{\kern0pt}slots}\ \isavar{E}\ \isavar{ar}\ \isavar{lv}\ \isavar{ante}\ \isavar{r}\ \isavar{{\isasympsi}}{\isasymrbrakk}\ {\isasymLongrightarrow}\ {\isasymnot}\ \isavar{slt}\ \isavar{r}\ \isavar{m}\ {\isacharparenleft}{\kern0pt}\isaconst{sri{\isacharunderscore}{\kern0pt}host{\isachardot}{\kern0pt}sri{\isacharunderscore}{\kern0pt}lev}\ \isavar{slt}\ \isavar{E}\ \isavar{ar}\ \isavar{lv}\ \isavar{ante}\ \isavar{r}\ \isavar{{\isasympsi}}{\isacharparenright}{\kern0pt}}%
}%
\SNIP{Hybrids-Paper-Statements:thm:sri-lev-num+1-0}{%
\isakeywordONE{thm}\isamarkupfalse%
\ sri{\isacharunderscore}{\kern0pt}lev{\isacharunderscore}{\kern0pt}num%
\isanewline%
}%
\SNIP{Hybrids-Paper-Statements:thm:sri-lev-num+1-1}{%
\isa{{\isasymlbrakk}\isaconst{sri{\isacharunderscore}{\kern0pt}host}\ \isavar{slt}\ \isavar{sR}\ \isavar{E}\ \isavar{ar}\ \isavar{lv}\ \isavar{ante}\ \isavar{X}{\isacharsemicolon}{\kern0pt}\ {\isasymAnd}\isabound{r}{\isachardot}{\kern0pt}\ \isavar{slt}\ \isabound{r}\ {\isacharequal}{\kern0pt}\ {\isacharparenleft}{\kern0pt}{\isacharless}{\kern0pt}{\isacharparenright}{\kern0pt}{\isasymrbrakk}\ {\isasymLongrightarrow}\ \isaconst{sri{\isacharunderscore}{\kern0pt}host{\isachardot}{\kern0pt}sri{\isacharunderscore}{\kern0pt}lev}\ \isavar{slt}\ \isavar{E}\ \isavar{ar}\ \isavar{lv}\ \isavar{ante}\ \isavar{r}\ \isavar{{\isasympsi}}\ {\isacharequal}{\kern0pt}\ {\isacharparenleft}{\kern0pt}if\ {\isasymexists}\isabound{k}\ \isabound{ns}{\isachardot}{\kern0pt}\ \isaconst{sri{\isacharunderscore}{\kern0pt}host{\isachardot}{\kern0pt}sri{\isacharunderscore}{\kern0pt}node}\ \isavar{E}\ \isavar{ar}\ \isavar{lv}\ \isavar{ante}\ \isavar{r}\ \isavar{{\isasympsi}}\ \isabound{k}\ \isabound{ns}\ then\ LEAST\ \isabound{n}{\isachardot}{\kern0pt}\ {\isasymexists}\isabound{k}\ \isabound{ns}{\isachardot}{\kern0pt}\ \isaconst{sri{\isacharunderscore}{\kern0pt}host{\isachardot}{\kern0pt}sri{\isacharunderscore}{\kern0pt}node}\ \isavar{E}\ \isavar{ar}\ \isavar{lv}\ \isavar{ante}\ \isavar{r}\ \isavar{{\isasympsi}}\ \isabound{k}\ \isabound{ns}\ {\isasymand}\ \isaconst{sri{\isacharunderscore}{\kern0pt}host{\isachardot}{\kern0pt}sri{\isacharunderscore}{\kern0pt}sv}\ \isavar{ar}\ \isabound{k}\ \isabound{ns}\ {\isacharequal}{\kern0pt}\ \isabound{n}\ else\ {\isadigit{0}}{\isacharparenright}{\kern0pt}}%
}%
\SNIP{Hybrids-Paper-Statements:thm:sri-lev-le-num+1-0}{%
\isakeywordONE{thm}\isamarkupfalse%
\ sri{\isacharunderscore}{\kern0pt}lev{\isacharunderscore}{\kern0pt}le{\isacharunderscore}{\kern0pt}num%
\isanewline%
}%
\SNIP{Hybrids-Paper-Statements:thm:sri-lev-le-num+1-1}{%
\isa{{\isasymlbrakk}\isaconst{sri{\isacharunderscore}{\kern0pt}host}\ \isavar{slt}\ \isavar{sR}\ \isavar{E}\ \isavar{ar}\ \isavar{lv}\ \isavar{ante}\ \isavar{X}{\isacharsemicolon}{\kern0pt}\ {\isasymAnd}\isabound{r}{\isachardot}{\kern0pt}\ \isavar{slt}\ \isabound{r}\ {\isacharequal}{\kern0pt}\ {\isacharparenleft}{\kern0pt}{\isacharless}{\kern0pt}{\isacharparenright}{\kern0pt}{\isacharsemicolon}{\kern0pt}\ \isaconst{sri{\isacharunderscore}{\kern0pt}host{\isachardot}{\kern0pt}sri{\isacharunderscore}{\kern0pt}node}\ \isavar{E}\ \isavar{ar}\ \isavar{lv}\ \isavar{ante}\ \isavar{r}\ \isavar{{\isasympsi}}\ \isavar{k}\ \isavar{ns}{\isasymrbrakk}\ {\isasymLongrightarrow}\ \isaconst{sri{\isacharunderscore}{\kern0pt}host{\isachardot}{\kern0pt}sri{\isacharunderscore}{\kern0pt}lev}\ \isavar{slt}\ \isavar{E}\ \isavar{ar}\ \isavar{lv}\ \isavar{ante}\ \isavar{r}\ \isavar{{\isasympsi}}\ {\isasymle}\ \isaconst{sri{\isacharunderscore}{\kern0pt}host{\isachardot}{\kern0pt}sri{\isacharunderscore}{\kern0pt}sv}\ \isavar{ar}\ \isavar{k}\ \isavar{ns}}%
}%
\SNIP{Hybrids-Paper-Statements:thm:sri-rga-value+1-0}{%
\isakeywordONE{thm}\isamarkupfalse%
\ sri{\isacharunderscore}{\kern0pt}rga{\isacharunderscore}{\kern0pt}value%
\isanewline%
}%
\SNIP{Hybrids-Paper-Statements:thm:sri-rga-value+1-1}{%
\isa{{\isasymlbrakk}\isaconst{sri{\isacharunderscore}{\kern0pt}host}\ \isavar{slt}\ \isavar{sR}\ \isavar{E}\ \isavar{ar}\ \isavar{lv}\ \isavar{ante}\ \isavar{X}{\isacharsemicolon}{\kern0pt}\ \isaconst{wosr}\ \isavar{s}\ \isavar{t}\ \isavar{r}{\isasymrbrakk}\ {\isasymLongrightarrow}\ {\isasymexists}\isabound{s{\isacharprime}{\kern0pt}}{\isachardot}{\kern0pt}\ \isaconst{sri{\isacharunderscore}{\kern0pt}host{\isachardot}{\kern0pt}rko}\ \isavar{E}\ \isavar{ar}\ \isavar{lv}\ \isavar{ante}\ \isavar{X}\ \isavar{bnd}\ \isavar{L}\ \isavar{Kp}\ \isabound{s{\isacharprime}{\kern0pt}}\ \isavar{t}\ \isavar{r}}%
}%
\SNIP{Hybrids-Paper-Statements:thm:sri-acc-true+1-0}{%
\isakeywordONE{thm}\isamarkupfalse%
\ sri{\isacharunderscore}{\kern0pt}acc{\isacharunderscore}{\kern0pt}true%
\isanewline%
}%
\SNIP{Hybrids-Paper-Statements:thm:sri-acc-true+1-1}{%
\isa{{\isasymlbrakk}\isaconst{sri{\isacharunderscore}{\kern0pt}host}\ \isavar{slt}\ \isavar{sR}\ \isavar{E}\ \isavar{ar}\ \isavar{lv}\ \isavar{ante}\ \isavar{X}{\isacharsemicolon}{\kern0pt}\ \isaconst{Syntax{\isacharunderscore}{\kern0pt}Term{\isachardot}{\kern0pt}closed}\ \isavar{Q}{\isacharsemicolon}{\kern0pt}\ {\isasymAnd}\isabound{n}\ \isabound{a}{\isachardot}{\kern0pt}\ {\isasymexists}\isabound{s}{\isachardot}{\kern0pt}\ \isaconst{sri{\isacharunderscore}{\kern0pt}host{\isachardot}{\kern0pt}rko}\ \isavar{E}\ \isavar{ar}\ \isavar{lv}\ \isavar{ante}\ \isavar{X}\ \isavar{bnd}\ \isavar{L}\ \isavar{Kp}\ \isabound{s}\ {\isacharparenleft}{\kern0pt}\isavar{Q}\ \isactrlbold {\isasymcdot}\ {\isacharparenleft}{\kern0pt}\isactrlbold n\isabound{n}{\isacharparenright}{\kern0pt}\ \isactrlbold {\isasymcdot}\ {\isacharparenleft}{\kern0pt}\isactrlbold n\isabound{a}{\isacharparenright}{\kern0pt}{\isacharparenright}{\kern0pt}\ {\isasymlbrace}\isavar{rel}\ \isabound{n}\ \isabound{a}{\isasymrbrace}{\isacharsemicolon}{\kern0pt}\ \isaconst{sri{\isacharunderscore}{\kern0pt}host{\isachardot}{\kern0pt}rko}\ \isavar{E}\ \isavar{ar}\ \isavar{lv}\ \isavar{ante}\ \isavar{X}\ \isavar{bnd}\ \isavar{L}\ \isavar{Kp}\ \isavar{s}\ {\isacharparenleft}{\kern0pt}\isaconst{sri{\isacharunderscore}{\kern0pt}acc}\ \isavar{Q}\ \isactrlbold {\isasymcdot}\ {\isacharparenleft}{\kern0pt}\isactrlbold n\isavar{a}{\isacharparenright}{\kern0pt}{\isacharparenright}{\kern0pt}\ {\isasymlbrace}\isaconst{True}{\isasymrbrace}{\isasymrbrakk}\ {\isasymLongrightarrow}\ \isavar{a}\ {\isasymin}\ \isaconst{Wellfounded{\isachardot}{\kern0pt}acc}\ {\isacharbraceleft}{\kern0pt}{\isacharparenleft}{\kern0pt}\isabound{x}{\isacharcomma}{\kern0pt}\ \isabound{y}{\isacharparenright}{\kern0pt}{\isachardot}{\kern0pt}\ \isavar{rel}\ \isabound{x}\ \isabound{y}{\isacharbraceright}{\kern0pt}}%
}%
\SNIP{Hybrids-Paper-Statements:context:rga+3-0}{%
\isakeywordONE{context}\isamarkupfalse%
\ rga%
}%
\SNIP{Hybrids-Paper-Statements:thm:sri-empty-eq+1-0}{%
\isakeywordONE{thm}\isamarkupfalse%
\ sri{\isacharunderscore}{\kern0pt}empty{\isacharunderscore}{\kern0pt}eq%
\isanewline%
}%
\SNIP{Hybrids-Paper-Statements:thm:sri-empty-eq+1-1}{%
\isa{\isaconst{sri{\isacharunderscore}{\kern0pt}host{\isachardot}{\kern0pt}sri{\isacharunderscore}{\kern0pt}derives}\ {\isacharbraceleft}{\kern0pt}{\isacharbraceright}{\kern0pt}\ \isavar{ar}\ \isavar{ante}\ \isaconst{sri{\isacharunderscore}{\kern0pt}noX}\ {\isacharparenleft}{\kern0pt}{\isasymlambda}{\isacharunderscore}{\kern0pt}\ {\isacharunderscore}{\kern0pt}{\isachardot}{\kern0pt}\ {\isacharbrackleft}{\kern0pt}{\isacharbrackright}{\kern0pt}{\isacharparenright}{\kern0pt}\ {\isacharequal}{\kern0pt}\ \isaconst{derives}\isasep\isanewline%
}%
\SNIP{Hybrids-Paper-Statements:thm:sri-empty-eq+1-2}{%
\isaconst{prf{\isacharunderscore}{\kern0pt}derives{\isachardot}{\kern0pt}entails}\ {\isacharparenleft}{\kern0pt}\isaconst{sri{\isacharunderscore}{\kern0pt}host{\isachardot}{\kern0pt}sri{\isacharunderscore}{\kern0pt}derives}\ {\isacharbraceleft}{\kern0pt}{\isacharbraceright}{\kern0pt}\ \isavar{ar}\ \isavar{ante}\ \isaconst{sri{\isacharunderscore}{\kern0pt}noX}\ {\isacharparenleft}{\kern0pt}{\isasymlambda}{\isacharunderscore}{\kern0pt}\ {\isacharunderscore}{\kern0pt}{\isachardot}{\kern0pt}\ {\isacharbrackleft}{\kern0pt}{\isacharbrackright}{\kern0pt}{\isacharparenright}{\kern0pt}{\isacharparenright}{\kern0pt}\ {\isacharequal}{\kern0pt}\ {\isacharparenleft}{\kern0pt}{\isasymturnstile}{\isacharparenright}{\kern0pt}\isasep\isanewline%
}%
\SNIP{Hybrids-Paper-Statements:thm:sri-empty-eq+1-3}{%
\isaconst{sri{\isacharunderscore}{\kern0pt}host{\isachardot}{\kern0pt}rko}\ {\isacharbraceleft}{\kern0pt}{\isacharbraceright}{\kern0pt}\ \isavar{ar}\ \isavar{lv}\ \isavar{ante}\ \isaconst{sri{\isacharunderscore}{\kern0pt}noX}\ {\isacharparenleft}{\kern0pt}{\isasymlambda}{\isacharunderscore}{\kern0pt}\ {\isacharunderscore}{\kern0pt}{\isachardot}{\kern0pt}\ {\isacharbrackleft}{\kern0pt}{\isacharbrackright}{\kern0pt}{\isacharparenright}{\kern0pt}\ \isavar{L}\ \isavar{Kp}\ {\isacharequal}{\kern0pt}\ \isaconst{gsem{\isachardot}{\kern0pt}gwosr}\ \isaconst{derives}\isasep\isanewline%
}%
\SNIP{Hybrids-Paper-Statements:thm:sri-empty-eq+1-4}{%
\isaconst{sri{\isacharunderscore}{\kern0pt}host{\isachardot}{\kern0pt}rkh}\ {\isacharbraceleft}{\kern0pt}{\isacharbraceright}{\kern0pt}\ \isavar{ar}\ \isavar{lv}\ \isavar{ante}\ \isaconst{sri{\isacharunderscore}{\kern0pt}noX}\ {\isacharparenleft}{\kern0pt}{\isasymlambda}{\isacharunderscore}{\kern0pt}\ {\isacharunderscore}{\kern0pt}{\isachardot}{\kern0pt}\ {\isacharbrackleft}{\kern0pt}{\isacharbrackright}{\kern0pt}{\isacharparenright}{\kern0pt}\ \isavar{L}\ \isavar{Kp}\ \isavar{s}\ \isavar{t}\ {\isacharparenleft}{\kern0pt}\isaconst{rkhR}\ \isavar{w}{\isacharparenright}{\kern0pt}\ {\isacharequal}{\kern0pt}\ \isaconst{gsem{\isachardot}{\kern0pt}gwhev}\ \isaconst{derives}\ \isavar{s}\ \isavar{t}\ \isavar{w}\isasep\isanewline%
}%
\SNIP{Hybrids-Paper-Statements:thm:sri-empty-eq+1-5}{%
{\isasymnot}\ \isaconst{sri{\isacharunderscore}{\kern0pt}host{\isachardot}{\kern0pt}rkh}\ {\isacharbraceleft}{\kern0pt}{\isacharbraceright}{\kern0pt}\ \isavar{ar}\ \isavar{lv}\ \isavar{ante}\ \isaconst{sri{\isacharunderscore}{\kern0pt}noX}\ {\isacharparenleft}{\kern0pt}{\isasymlambda}{\isacharunderscore}{\kern0pt}\ {\isacharunderscore}{\kern0pt}{\isachardot}{\kern0pt}\ {\isacharbrackleft}{\kern0pt}{\isacharbrackright}{\kern0pt}{\isacharparenright}{\kern0pt}\ \isavar{L}\ \isavar{Kp}\ \isavar{s}\ \isavar{t}\ {\isacharparenleft}{\kern0pt}\isaconst{rkhI}\ \isavar{k}\ \isavar{ts}{\isacharparenright}{\kern0pt}\isasep\isanewline%
}%
\SNIP{Hybrids-Paper-Statements:thm:sri-empty-eq+1-6}{%
\isaconst{sri{\isacharunderscore}{\kern0pt}host{\isachardot}{\kern0pt}rko}\ {\isacharbraceleft}{\kern0pt}{\isacharbraceright}{\kern0pt}\ \isavar{ar}\ \isavar{lv}\ \isavar{ante}\ \isaconst{sri{\isacharunderscore}{\kern0pt}noX}\ {\isacharparenleft}{\kern0pt}{\isasymlambda}{\isacharunderscore}{\kern0pt}\ {\isacharunderscore}{\kern0pt}{\isachardot}{\kern0pt}\ {\isacharbrackleft}{\kern0pt}{\isacharbrackright}{\kern0pt}{\isacharparenright}{\kern0pt}\ {\isacharparenleft}{\kern0pt}\isaconst{sri{\isacharunderscore}{\kern0pt}host{\isachardot}{\kern0pt}sri{\isacharunderscore}{\kern0pt}L}\ \isaconst{sri{\isacharunderscore}{\kern0pt}nlt}\ {\isacharbraceleft}{\kern0pt}{\isacharbraceright}{\kern0pt}\ \isavar{ar}\ \isavar{lv}\ \isavar{ante}\ \isaconst{sri{\isacharunderscore}{\kern0pt}noX}\ {\isacharparenleft}{\kern0pt}{\isasymlambda}{\isacharunderscore}{\kern0pt}\ {\isacharunderscore}{\kern0pt}{\isachardot}{\kern0pt}\ {\isacharbrackleft}{\kern0pt}{\isacharbrackright}{\kern0pt}{\isacharparenright}{\kern0pt}{\isacharparenright}{\kern0pt}\ {\isacharparenleft}{\kern0pt}{\isasymlambda}{\isacharunderscore}{\kern0pt}{\isachardot}{\kern0pt}\ \isaconst{True}{\isacharparenright}{\kern0pt}\ {\isacharequal}{\kern0pt}\ \isaconst{wosr}}%
}%
\SNIP{Hybrids-Paper-Statements:thm:sri-sound-noX+1-0}{%
\isakeywordONE{thm}\isamarkupfalse%
\ sri{\isacharunderscore}{\kern0pt}sound{\isacharunderscore}{\kern0pt}noX%
\isanewline%
}%
\SNIP{Hybrids-Paper-Statements:thm:sri-sound-noX+1-1}{%
\isa{{\isasymlbrakk}\isaconst{sri{\isacharunderscore}{\kern0pt}tab}\ \isavar{slt}\ \isavar{sR}\ \isavar{E}\ \isavar{ar}\ \isavar{lv}\ \isavar{ante}{\isacharsemicolon}{\kern0pt}\ \isaconst{sri{\isacharunderscore}{\kern0pt}ordv}\ \isavar{slt}\ \isavar{sR}{\isasymrbrakk}\ {\isasymLongrightarrow}\ \isaconst{sri{\isacharunderscore}{\kern0pt}sound}\ \isavar{slt}\ \isavar{sR}\ \isavar{E}\ \isavar{ar}\ \isavar{lv}\ \isavar{ante}\ \isaconst{sri{\isacharunderscore}{\kern0pt}noX}}%
}%
\SNIP{Hybrids-Paper-Statements:thm:sri-bad-bot+1-0}{%
\isakeywordONE{thm}\isamarkupfalse%
\ sri{\isacharunderscore}{\kern0pt}bad{\isacharunderscore}{\kern0pt}bot%
\isanewline%
}%
\SNIP{Hybrids-Paper-Statements:thm:sri-bad-bot+1-1}{%
\isa{\isaconst{prf{\isacharunderscore}{\kern0pt}derives{\isachardot}{\kern0pt}entails}\ {\isacharparenleft}{\kern0pt}\isaconst{sri{\isacharunderscore}{\kern0pt}host{\isachardot}{\kern0pt}sri{\isacharunderscore}{\kern0pt}derives}\ {\isacharbraceleft}{\kern0pt}{\isadigit{1}}{\isadigit{0}}{\isacharbraceright}{\kern0pt}\ {\isacharparenleft}{\kern0pt}{\isasymlambda}{\isacharunderscore}{\kern0pt}{\isachardot}{\kern0pt}\ {\isadigit{1}}{\isacharparenright}{\kern0pt}\ \isaconst{sri{\isacharunderscore}{\kern0pt}bad{\isacharunderscore}{\kern0pt}ante}\ \isaconst{sri{\isacharunderscore}{\kern0pt}noX}\ {\isacharparenleft}{\kern0pt}{\isasymlambda}{\isacharunderscore}{\kern0pt}\ {\isacharunderscore}{\kern0pt}{\isachardot}{\kern0pt}\ {\isacharbrackleft}{\kern0pt}{\isacharbrackright}{\kern0pt}{\isacharparenright}{\kern0pt}{\isacharparenright}{\kern0pt}\ {\isacharbraceleft}{\kern0pt}{\isacharbar}{\kern0pt}{\isacharbar}{\kern0pt}{\isacharbraceright}{\kern0pt}\ {\isacharparenleft}{\kern0pt}\isactrlbold {\isadigit{0}}\ \isactrlbold {\isacharequal}{\kern0pt}\ \isactrlbold n{\isadigit{1}}{\isacharparenright}{\kern0pt}}%
}%
\SNIP{Hybrids-Paper-Statements:thm:sri-bad-not-tab+1-0}{%
\isakeywordONE{thm}\isamarkupfalse%
\ sri{\isacharunderscore}{\kern0pt}bad{\isacharunderscore}{\kern0pt}not{\isacharunderscore}{\kern0pt}tab%
\isanewline%
}%
\SNIP{Hybrids-Paper-Statements:thm:sri-bad-not-tab+1-1}{%
\isa{{\isasymnot}\ \isaconst{sri{\isacharunderscore}{\kern0pt}tab}\ \isavar{slt}\ \isavar{sR}\ {\isacharbraceleft}{\kern0pt}{\isadigit{1}}{\isadigit{0}}{\isacharbraceright}{\kern0pt}\ {\isacharparenleft}{\kern0pt}{\isasymlambda}{\isacharunderscore}{\kern0pt}{\isachardot}{\kern0pt}\ {\isadigit{1}}{\isacharparenright}{\kern0pt}\ \isavar{lv}\ \isaconst{sri{\isacharunderscore}{\kern0pt}bad{\isacharunderscore}{\kern0pt}ante}}%
}%
\SNIP{Hybrids-Paper-Statements:thm:grk-tab+1-0}{%
\isakeywordONE{thm}\isamarkupfalse%
\ grk{\isacharunderscore}{\kern0pt}tab%
\isanewline%
}%
\SNIP{Hybrids-Paper-Statements:thm:grk-tab+1-1}{%
\isa{\isaconst{sri{\isacharunderscore}{\kern0pt}ord}\ \isavar{sR}\ {\isasymLongrightarrow}\ \isaconst{sri{\isacharunderscore}{\kern0pt}tab}\ \isavar{slt}\ \isavar{sR}\ \isaconst{grk{\isacharunderscore}{\kern0pt}E}\ \isaconst{grk{\isacharunderscore}{\kern0pt}ar}\ \isaconst{grk{\isacharunderscore}{\kern0pt}lv}\ \isaconst{grk{\isacharunderscore}{\kern0pt}ante}}%
}%
\SNIP{Hybrids-Paper-Statements:thm:grk-sound+1-0}{%
\isakeywordONE{thm}\isamarkupfalse%
\ grk{\isacharunderscore}{\kern0pt}sound%
\isanewline%
}%
\SNIP{Hybrids-Paper-Statements:thm:grk-sound+1-1}{%
\isa{\isaconst{sri{\isacharunderscore}{\kern0pt}sound}\ \isaconst{sri{\isacharunderscore}{\kern0pt}nlt}\ \isaconst{sri{\isacharunderscore}{\kern0pt}nR}\ \isaconst{grk{\isacharunderscore}{\kern0pt}E}\ \isaconst{grk{\isacharunderscore}{\kern0pt}ar}\ \isaconst{grk{\isacharunderscore}{\kern0pt}lv}\ \isaconst{grk{\isacharunderscore}{\kern0pt}ante}\ \isaconst{sri{\isacharunderscore}{\kern0pt}noX}}%
}%
\SNIP{Hybrids-Paper-Statements:thm:grk-consistent+1-0}{%
\isakeywordONE{thm}\isamarkupfalse%
\ grk{\isacharunderscore}{\kern0pt}consistent%
\isanewline%
}%
\SNIP{Hybrids-Paper-Statements:thm:grk-consistent+1-1}{%
\isa{{\isasymnot}\ \isaconst{grk{\isacharunderscore}{\kern0pt}ent}\ {\isacharbraceleft}{\kern0pt}{\isacharbar}{\kern0pt}{\isacharbar}{\kern0pt}{\isacharbraceright}{\kern0pt}\ {\isacharparenleft}{\kern0pt}\isactrlbold {\isadigit{0}}\ \isactrlbold {\isacharequal}{\kern0pt}\ \isactrlbold n{\isadigit{1}}{\isacharparenright}{\kern0pt}}%
}%
\SNIP{Hybrids-Paper-Statements:thm:grk-rim-host-top+1-0}{%
\isakeywordONE{thm}\isamarkupfalse%
\ grk{\isacharunderscore}{\kern0pt}rim{\isacharunderscore}{\kern0pt}host{\isacharunderscore}{\kern0pt}top%
\isanewline%
}%
\SNIP{Hybrids-Paper-Statements:thm:grk-rim-host-top+1-1}{%
\isa{\isaconst{rim{\isacharunderscore}{\kern0pt}host{\isacharunderscore}{\kern0pt}top}\ {\isacharparenleft}{\kern0pt}\isaconst{wftx}\ \isaconst{grk{\isacharunderscore}{\kern0pt}E}{\isacharparenright}{\kern0pt}\ {\isacharparenleft}{\kern0pt}\isaconst{hstepx}\ \isaconst{grk{\isacharunderscore}{\kern0pt}E}{\isacharparenright}{\kern0pt}\ \isaconst{grk{\isacharunderscore}{\kern0pt}ent}\ \isaconst{grk{\isacharunderscore}{\kern0pt}imp}}%
}%
\SNIP{Hybrids-Paper-Statements:thm:grk-soundT+1-0}{%
\isakeywordONE{thm}\isamarkupfalse%
\ grk{\isacharunderscore}{\kern0pt}soundT%
\isanewline%
}%
\SNIP{Hybrids-Paper-Statements:thm:grk-soundT+1-1}{%
\isa{{\isasymlbrakk}\isaconst{gml{\isacharunderscore}{\kern0pt}der}\ \isavar{J}{\isacharsemicolon}{\kern0pt}\ \isaconst{gms{\isacharunderscore}{\kern0pt}gml{\isacharunderscore}{\kern0pt}vctx}\ {\isacharparenleft}{\kern0pt}\isaconst{gms{\isacharunderscore}{\kern0pt}gml{\isacharunderscore}{\kern0pt}ctx}\ \isavar{J}{\isacharparenright}{\kern0pt}{\isasymrbrakk}\ {\isasymLongrightarrow}\ \isaconst{rim{\isacharunderscore}{\kern0pt}host{\isachardot}{\kern0pt}rim{\isacharunderscore}{\kern0pt}holds}\ \isaconst{grk{\isacharunderscore}{\kern0pt}ent}\ {\isacharparenleft}{\kern0pt}{\isasymlambda}{\isacharunderscore}{\kern0pt}{\isachardot}{\kern0pt}\ \isaconst{True}{\isacharparenright}{\kern0pt}\ \isaconst{grk{\isacharunderscore}{\kern0pt}imp}\ \isavar{J}}%
}%
\SNIP{Hybrids-Paper-Statements:thm:grk-soundT-El+1-0}{%
\isakeywordONE{thm}\isamarkupfalse%
\ grk{\isacharunderscore}{\kern0pt}soundT{\isacharunderscore}{\kern0pt}El%
\isanewline%
}%
\SNIP{Hybrids-Paper-Statements:thm:grk-soundT-El+1-1}{%
\isa{{\isasymlbrakk}\isaconst{gml{\isacharunderscore}{\kern0pt}der}\ {\isacharparenleft}{\kern0pt}\isaconst{JEl}\ \isavar{{\isasymGamma}}\ \isavar{a}\ \isavar{A}{\isacharparenright}{\kern0pt}{\isacharsemicolon}{\kern0pt}\ \isaconst{gms{\isacharunderscore}{\kern0pt}gml{\isacharunderscore}{\kern0pt}vctx}\ \isavar{{\isasymGamma}}{\isacharsemicolon}{\kern0pt}\ \isaconst{rim{\isacharunderscore}{\kern0pt}host{\isachardot}{\kern0pt}rim{\isacharunderscore}{\kern0pt}Rel}\ \isaconst{grk{\isacharunderscore}{\kern0pt}ent}\ \isaconst{grk{\isacharunderscore}{\kern0pt}imp}\ \isavar{{\isasymTheta}}\ {\isacharparenleft}{\kern0pt}\isaconst{map}\ \isaconst{gms{\isacharunderscore}{\kern0pt}erT}\ \isavar{{\isasymGamma}}{\isacharparenright}{\kern0pt}\ \isavar{{\isasymtau}}\ \isavar{{\isasymrho}}\ \isavar{{\isasymtau}{\isacharprime}{\kern0pt}}\ \isavar{{\isasymrho}{\isacharprime}{\kern0pt}}{\isasymrbrakk}\ {\isasymLongrightarrow}\ \isaconst{grk{\isacharunderscore}{\kern0pt}ent}\ \isavar{{\isasymTheta}}\ {\isacharparenleft}{\kern0pt}\isaconst{rim{\isacharunderscore}{\kern0pt}per}\ \isaconst{grk{\isacharunderscore}{\kern0pt}imp}\ {\isacharparenleft}{\kern0pt}\isaconst{gms{\isacharunderscore}{\kern0pt}erT}\ \isavar{A}{\isacharparenright}{\kern0pt}\ \isavar{{\isasymtau}}\ \isavar{{\isasymrho}}\ {\isacharparenleft}{\kern0pt}\isaconst{gmkC}\ {\isacharparenleft}{\kern0pt}\isaconst{gms{\isacharunderscore}{\kern0pt}subO}\ \isavar{{\isasymtau}}\ {\isacharparenleft}{\kern0pt}\isaconst{gms{\isacharunderscore}{\kern0pt}erO}\ \isavar{a}{\isacharparenright}{\kern0pt}{\isacharparenright}{\kern0pt}\ \isavar{{\isasymrho}}{\isacharparenright}{\kern0pt}\ {\isacharparenleft}{\kern0pt}\isaconst{gmkC}\ {\isacharparenleft}{\kern0pt}\isaconst{gms{\isacharunderscore}{\kern0pt}subO}\ \isavar{{\isasymtau}{\isacharprime}{\kern0pt}}\ {\isacharparenleft}{\kern0pt}\isaconst{gms{\isacharunderscore}{\kern0pt}erO}\ \isavar{a}{\isacharparenright}{\kern0pt}{\isacharparenright}{\kern0pt}\ \isavar{{\isasymrho}{\isacharprime}{\kern0pt}}{\isacharparenright}{\kern0pt}{\isacharparenright}{\kern0pt}}%
}%
\SNIP{Hybrids-Paper-Statements:thm:grk-total-N+1-0}{%
\isakeywordONE{thm}\isamarkupfalse%
\ grk{\isacharunderscore}{\kern0pt}total{\isacharunderscore}{\kern0pt}N%
\isanewline%
}%
\SNIP{Hybrids-Paper-Statements:thm:grk-total-N+1-1}{%
\isa{\isaconst{gml{\isacharunderscore}{\kern0pt}der}\ {\isacharparenleft}{\kern0pt}\isaconst{JEl}\ {\isacharbrackleft}{\kern0pt}{\isacharbrackright}{\kern0pt}\ \isavar{c}\ \isaconst{gmlNat}{\isacharparenright}{\kern0pt}\ {\isasymLongrightarrow}\ \isaconst{grk{\isacharunderscore}{\kern0pt}ent}\ {\isasymemptyset}\ {\isacharparenleft}{\kern0pt}\isaconst{dper}\ \isaconst{DN}\ {\isacharparenleft}{\kern0pt}\isaconst{gmkC}\ {\isacharparenleft}{\kern0pt}\isaconst{gms{\isacharunderscore}{\kern0pt}erO}\ \isavar{c}{\isacharparenright}{\kern0pt}\ {\isacharbrackleft}{\kern0pt}{\isacharbrackright}{\kern0pt}{\isacharparenright}{\kern0pt}\ {\isacharparenleft}{\kern0pt}\isaconst{gmkC}\ {\isacharparenleft}{\kern0pt}\isaconst{gms{\isacharunderscore}{\kern0pt}erO}\ \isavar{c}{\isacharparenright}{\kern0pt}\ {\isacharbrackleft}{\kern0pt}{\isacharbrackright}{\kern0pt}{\isacharparenright}{\kern0pt}{\isacharparenright}{\kern0pt}}%
}%
\SNIP{Hybrids-Paper-Statements:thm:grk-codeval-N+1-0}{%
\isakeywordONE{thm}\isamarkupfalse%
\ grk{\isacharunderscore}{\kern0pt}codeval{\isacharunderscore}{\kern0pt}N%
\isanewline%
}%
\SNIP{Hybrids-Paper-Statements:thm:grk-codeval-N+1-1}{%
\isa{\isaconst{gml{\isacharunderscore}{\kern0pt}der}\ {\isacharparenleft}{\kern0pt}\isaconst{JEl}\ {\isacharbrackleft}{\kern0pt}{\isacharbrackright}{\kern0pt}\ \isavar{c}\ \isaconst{gmlNat}{\isacharparenright}{\kern0pt}\ {\isasymLongrightarrow}\ {\isasymexists}{\isacharbang}{\kern0pt}\isabound{n}{\isachardot}{\kern0pt}\ \isaconst{grk{\isacharunderscore}{\kern0pt}ent}\ {\isasymemptyset}\ {\isacharparenleft}{\kern0pt}\isaconst{cmVal}\ {\isacharparenleft}{\kern0pt}\isaconst{gmkC}\ {\isacharparenleft}{\kern0pt}\isaconst{gms{\isacharunderscore}{\kern0pt}erO}\ \isavar{c}{\isacharparenright}{\kern0pt}\ {\isacharbrackleft}{\kern0pt}{\isacharbrackright}{\kern0pt}{\isacharparenright}{\kern0pt}\ {\isacharparenleft}{\kern0pt}\isactrlbold n\isabound{n}{\isacharparenright}{\kern0pt}{\isacharparenright}{\kern0pt}}%
}%
\SNIP{Hybrids-Paper-Statements:thm:grk-codeval-fun+1-0}{%
\isakeywordONE{thm}\isamarkupfalse%
\ grk{\isacharunderscore}{\kern0pt}codeval{\isacharunderscore}{\kern0pt}fun%
\isanewline%
}%
\SNIP{Hybrids-Paper-Statements:thm:grk-codeval-fun+1-1}{%
\isa{\isaconst{gml{\isacharunderscore}{\kern0pt}der}\ {\isacharparenleft}{\kern0pt}\isaconst{JEl}\ {\isacharbrackleft}{\kern0pt}{\isacharbrackright}{\kern0pt}\ \isavar{f}\ \isaconst{gpg{\isacharunderscore}{\kern0pt}ctl{\isacharunderscore}{\kern0pt}PiNN}{\isacharparenright}{\kern0pt}\ {\isasymLongrightarrow}\ {\isasymexists}{\isacharbang}{\kern0pt}\isabound{n}{\isachardot}{\kern0pt}\ \isaconst{grk{\isacharunderscore}{\kern0pt}ent}\ {\isasymemptyset}\ {\isacharparenleft}{\kern0pt}\isaconst{cmVal}\ {\isacharparenleft}{\kern0pt}\isaconst{cmApp}\ {\isacharparenleft}{\kern0pt}\isaconst{gmkC}\ {\isacharparenleft}{\kern0pt}\isaconst{gms{\isacharunderscore}{\kern0pt}erO}\ \isavar{f}{\isacharparenright}{\kern0pt}\ {\isacharbrackleft}{\kern0pt}{\isacharbrackright}{\kern0pt}{\isacharparenright}{\kern0pt}\ {\isacharparenleft}{\kern0pt}\isaconst{cmNum}\ {\isacharparenleft}{\kern0pt}\isactrlbold n\isavar{m}{\isacharparenright}{\kern0pt}{\isacharparenright}{\kern0pt}{\isacharparenright}{\kern0pt}\ {\isacharparenleft}{\kern0pt}\isactrlbold n\isabound{n}{\isacharparenright}{\kern0pt}{\isacharparenright}{\kern0pt}}%
}%
\SNIP{Hybrids-Paper-Statements:thm:grk-codeval-N-rga+1-0}{%
\isakeywordONE{thm}\isamarkupfalse%
\ grk{\isacharunderscore}{\kern0pt}codeval{\isacharunderscore}{\kern0pt}N{\isacharunderscore}{\kern0pt}rga%
\isanewline%
}%
\SNIP{Hybrids-Paper-Statements:thm:grk-codeval-N-rga+1-1}{%
\isa{\isaconst{gml{\isacharunderscore}{\kern0pt}der}\ {\isacharparenleft}{\kern0pt}\isaconst{JEl}\ {\isacharbrackleft}{\kern0pt}{\isacharbrackright}{\kern0pt}\ \isavar{c}\ \isaconst{gmlNat}{\isacharparenright}{\kern0pt}\ {\isasymLongrightarrow}\ {\isasymexists}{\isacharbang}{\kern0pt}\isabound{n}{\isachardot}{\kern0pt}\ {\isasymemptyset}\ {\isasymturnstile}\ \isaconst{cmVal}\ {\isacharparenleft}{\kern0pt}\isaconst{gmkC}\ {\isacharparenleft}{\kern0pt}\isaconst{gms{\isacharunderscore}{\kern0pt}erO}\ \isavar{c}{\isacharparenright}{\kern0pt}\ {\isacharbrackleft}{\kern0pt}{\isacharbrackright}{\kern0pt}{\isacharparenright}{\kern0pt}\ {\isacharparenleft}{\kern0pt}\isactrlbold n\isabound{n}{\isacharparenright}{\kern0pt}}%
}%
\SNIP{Hybrids-Paper-Statements:thm:grk-codeval-fun-rga+1-0}{%
\isakeywordONE{thm}\isamarkupfalse%
\ grk{\isacharunderscore}{\kern0pt}codeval{\isacharunderscore}{\kern0pt}fun{\isacharunderscore}{\kern0pt}rga%
\isanewline%
}%
\SNIP{Hybrids-Paper-Statements:thm:grk-codeval-fun-rga+1-1}{%
\isa{\isaconst{gml{\isacharunderscore}{\kern0pt}der}\ {\isacharparenleft}{\kern0pt}\isaconst{JEl}\ {\isacharbrackleft}{\kern0pt}{\isacharbrackright}{\kern0pt}\ \isavar{f}\ \isaconst{gpg{\isacharunderscore}{\kern0pt}ctl{\isacharunderscore}{\kern0pt}PiNN}{\isacharparenright}{\kern0pt}\ {\isasymLongrightarrow}\ {\isasymexists}{\isacharbang}{\kern0pt}\isabound{n}{\isachardot}{\kern0pt}\ {\isasymemptyset}\ {\isasymturnstile}\ \isaconst{cmVal}\ {\isacharparenleft}{\kern0pt}\isaconst{cmApp}\ {\isacharparenleft}{\kern0pt}\isaconst{gmkC}\ {\isacharparenleft}{\kern0pt}\isaconst{gms{\isacharunderscore}{\kern0pt}erO}\ \isavar{f}{\isacharparenright}{\kern0pt}\ {\isacharbrackleft}{\kern0pt}{\isacharbrackright}{\kern0pt}{\isacharparenright}{\kern0pt}\ {\isacharparenleft}{\kern0pt}\isaconst{cmNum}\ {\isacharparenleft}{\kern0pt}\isactrlbold n\isavar{m}{\isacharparenright}{\kern0pt}{\isacharparenright}{\kern0pt}{\isacharparenright}{\kern0pt}\ {\isacharparenleft}{\kern0pt}\isactrlbold n\isabound{n}{\isacharparenright}{\kern0pt}}%
}%
\SNIP{Hybrids-Paper-Statements:thm:grk-consistent-calc+1-0}{%
\isakeywordONE{thm}\isamarkupfalse%
\ grk{\isacharunderscore}{\kern0pt}consistent{\isacharunderscore}{\kern0pt}calc%
\isanewline%
}%
\SNIP{Hybrids-Paper-Statements:thm:grk-consistent-calc+1-1}{%
\isa{{\isasymnot}\ \isaconst{gml{\isacharunderscore}{\kern0pt}der}\ {\isacharparenleft}{\kern0pt}\isaconst{JEl}\ {\isacharbrackleft}{\kern0pt}{\isacharbrackright}{\kern0pt}\ \isavar{c}\ {\isacharparenleft}{\kern0pt}\isaconst{gmlFin}\ {\isadigit{0}}{\isacharparenright}{\kern0pt}{\isacharparenright}{\kern0pt}\isasep\isanewline%
}%
\SNIP{Hybrids-Paper-Statements:thm:grk-consistent-calc+1-2}{%
{\isasymnot}\ \isaconst{gml{\isacharunderscore}{\kern0pt}der}\ {\isacharparenleft}{\kern0pt}\isaconst{JElEq}\ {\isacharbrackleft}{\kern0pt}{\isacharbrackright}{\kern0pt}\ \isaconst{gmlZero}\ {\isacharparenleft}{\kern0pt}\isaconst{gmlSuc}\ \isaconst{gmlZero}{\isacharparenright}{\kern0pt}\ \isaconst{gmlNat}{\isacharparenright}{\kern0pt}}%
}%
\SNIP{Hybrids-Paper-Statements:thm:grk-curry-no-value+1-0}{%
\isakeywordONE{thm}\isamarkupfalse%
\ grk{\isacharunderscore}{\kern0pt}curry{\isacharunderscore}{\kern0pt}no{\isacharunderscore}{\kern0pt}value%
\isanewline%
}%
\SNIP{Hybrids-Paper-Statements:thm:grk-curry-no-value+1-1}{%
\isa{{\isasymnot}\ \isaconst{sri{\isacharunderscore}{\kern0pt}host{\isachardot}{\kern0pt}rko}\ \isaconst{grk{\isacharunderscore}{\kern0pt}E}\ \isaconst{grk{\isacharunderscore}{\kern0pt}ar}\ \isaconst{grk{\isacharunderscore}{\kern0pt}lv}\ \isaconst{grk{\isacharunderscore}{\kern0pt}ante}\ \isaconst{sri{\isacharunderscore}{\kern0pt}noX}\ {\isacharparenleft}{\kern0pt}{\isasymlambda}{\isacharunderscore}{\kern0pt}\ {\isacharunderscore}{\kern0pt}{\isachardot}{\kern0pt}\ {\isacharbrackleft}{\kern0pt}{\isacharbrackright}{\kern0pt}{\isacharparenright}{\kern0pt}\ {\isacharparenleft}{\kern0pt}\isaconst{sri{\isacharunderscore}{\kern0pt}host{\isachardot}{\kern0pt}sri{\isacharunderscore}{\kern0pt}L}\ \isaconst{sri{\isacharunderscore}{\kern0pt}nlt}\ \isaconst{grk{\isacharunderscore}{\kern0pt}E}\ \isaconst{grk{\isacharunderscore}{\kern0pt}ar}\ \isaconst{grk{\isacharunderscore}{\kern0pt}lv}\ \isaconst{grk{\isacharunderscore}{\kern0pt}ante}\ \isaconst{sri{\isacharunderscore}{\kern0pt}noX}\ {\isacharparenleft}{\kern0pt}{\isasymlambda}{\isacharunderscore}{\kern0pt}\ {\isacharunderscore}{\kern0pt}{\isachardot}{\kern0pt}\ {\isacharbrackleft}{\kern0pt}{\isacharbrackright}{\kern0pt}{\isacharparenright}{\kern0pt}{\isacharparenright}{\kern0pt}\ {\isacharparenleft}{\kern0pt}{\isasymlambda}{\isacharunderscore}{\kern0pt}{\isachardot}{\kern0pt}\ \isaconst{True}{\isacharparenright}{\kern0pt}\ \isavar{s}\ {\isacharparenleft}{\kern0pt}\isaconst{grk{\isacharunderscore}{\kern0pt}curry}\ \isavar{D}{\isacharparenright}{\kern0pt}\ \isavar{r}}%
}%
\SNIP{Hybrids-Paper-Statements:thm:grk-curry-not-N+1-0}{%
\isakeywordONE{thm}\isamarkupfalse%
\ grk{\isacharunderscore}{\kern0pt}curry{\isacharunderscore}{\kern0pt}not{\isacharunderscore}{\kern0pt}N%
\isanewline%
}%
\SNIP{Hybrids-Paper-Statements:thm:grk-curry-not-N+1-1}{%
\isa{{\isasymnot}\ \isaconst{grk{\isacharunderscore}{\kern0pt}ent}\ {\isasymemptyset}\ {\isacharparenleft}{\kern0pt}\isaconst{grk{\isacharunderscore}{\kern0pt}curry}\ \isavar{D}\ \isactrlbold N{\isacharparenright}{\kern0pt}}%
}%
\SNIP{Hybrids-Paper-Statements:thm:grk-curry-former-not-derivable+1-0}{%
\isakeywordONE{thm}\isamarkupfalse%
\ grk{\isacharunderscore}{\kern0pt}curry{\isacharunderscore}{\kern0pt}former{\isacharunderscore}{\kern0pt}not{\isacharunderscore}{\kern0pt}derivable%
\isanewline%
}%
\SNIP{Hybrids-Paper-Statements:thm:grk-curry-former-not-derivable+1-1}{%
\isa{{\isasymnot}\ \isaconst{grk{\isacharunderscore}{\kern0pt}ent}\ {\isasymemptyset}\ {\isacharparenleft}{\kern0pt}\isaconst{grk{\isacharunderscore}{\kern0pt}imp}\ \isavar{D}\ {\isacharparenleft}{\kern0pt}\isaconst{grk{\isacharunderscore}{\kern0pt}curry}\ \isavar{D}{\isacharparenright}{\kern0pt}\ {\isacharparenleft}{\kern0pt}\isaconst{grk{\isacharunderscore}{\kern0pt}curry}\ \isavar{D}{\isacharparenright}{\kern0pt}\ {\isacharparenleft}{\kern0pt}\isaconst{grk{\isacharunderscore}{\kern0pt}curry}\ \isavar{D}{\isacharparenright}{\kern0pt}\ {\isacharbrackleft}{\kern0pt}{\isacharbrackright}{\kern0pt}\ \isavar{b}{\isacharparenright}{\kern0pt}}%
}%
\SNIP{Hybrids-Paper-Statements:thm:grk-curryN-former-not-derivable+1-0}{%
\isakeywordONE{thm}\isamarkupfalse%
\ grk{\isacharunderscore}{\kern0pt}curryN{\isacharunderscore}{\kern0pt}former{\isacharunderscore}{\kern0pt}not{\isacharunderscore}{\kern0pt}derivable%
\isanewline%
}%
\SNIP{Hybrids-Paper-Statements:thm:grk-curryN-former-not-derivable+1-1}{%
\isa{{\isasymnot}\ \isaconst{grk{\isacharunderscore}{\kern0pt}ent}\ {\isasymemptyset}\ {\isacharparenleft}{\kern0pt}\isaconst{grk{\isacharunderscore}{\kern0pt}imp}\ \isavar{D}\ {\isacharparenleft}{\kern0pt}\isaconst{grk{\isacharunderscore}{\kern0pt}curryN}\ \isavar{D}\ \isavar{n}{\isacharparenright}{\kern0pt}\ {\isacharparenleft}{\kern0pt}\isaconst{grk{\isacharunderscore}{\kern0pt}curryN}\ \isavar{D}\ \isavar{n}{\isacharparenright}{\kern0pt}\ {\isacharparenleft}{\kern0pt}\isaconst{grk{\isacharunderscore}{\kern0pt}curryN}\ \isavar{D}\ \isavar{n}{\isacharparenright}{\kern0pt}\ {\isacharparenleft}{\kern0pt}\isaconst{replicate}\ \isavar{n}\ {\isacharparenleft}{\kern0pt}\isaconst{grk{\isacharunderscore}{\kern0pt}curryN}\ \isavar{D}\ \isavar{n}{\isacharparenright}{\kern0pt}{\isacharparenright}{\kern0pt}\ \isavar{b}{\isacharparenright}{\kern0pt}}%
}%
\SNIP{Hybrids-Paper-Statements:thm:grk-curry-hyp-bot+1-0}{%
\isakeywordONE{thm}\isamarkupfalse%
\ grk{\isacharunderscore}{\kern0pt}curry{\isacharunderscore}{\kern0pt}hyp{\isacharunderscore}{\kern0pt}bot%
\isanewline%
}%
\SNIP{Hybrids-Paper-Statements:thm:grk-curry-hyp-bot+1-1}{%
\isa{\isaconst{grk{\isacharunderscore}{\kern0pt}ent}\ {\isacharparenleft}{\kern0pt}\isaconst{grk{\isacharunderscore}{\kern0pt}curry}\ {\isacharparenleft}{\kern0pt}\isaconst{gmsPi}\ {\isacharparenleft}{\kern0pt}\isaconst{gmsFin}\ {\isadigit{0}}{\isacharparenright}{\kern0pt}\ {\isacharparenleft}{\kern0pt}\isaconst{gmsFin}\ {\isadigit{0}}{\isacharparenright}{\kern0pt}{\isacharparenright}{\kern0pt}\ {\isasymtriangleright}\ \isavar{{\isasymGamma}}{\isacharparenright}{\kern0pt}\ {\isacharparenleft}{\kern0pt}\isactrlbold {\isadigit{0}}\ \isactrlbold {\isacharequal}{\kern0pt}\ \isactrlbold n{\isadigit{1}}{\isacharparenright}{\kern0pt}}%
}%
\SNIP{Hybrids-Paper-Statements:thm:grk-ex-app-zero+1-0}{%
\isakeywordONE{thm}\isamarkupfalse%
\ grk{\isacharunderscore}{\kern0pt}ex{\isacharunderscore}{\kern0pt}app{\isacharunderscore}{\kern0pt}zero%
\isanewline%
}%
\SNIP{Hybrids-Paper-Statements:thm:grk-ex-app-zero+1-1}{%
\isa{\isaconst{grk{\isacharunderscore}{\kern0pt}ent}\ {\isasymemptyset}\ {\isacharparenleft}{\kern0pt}\isaconst{cmVal}\ {\isacharparenleft}{\kern0pt}\isaconst{gmkC}\ {\isacharparenleft}{\kern0pt}\isaconst{gms{\isacharunderscore}{\kern0pt}erO}\ {\isacharparenleft}{\kern0pt}\isaconst{gmlApp}\ \isaconst{grk{\isacharunderscore}{\kern0pt}ex{\isacharunderscore}{\kern0pt}A{\isadigit{0}}}\ \isaconst{grk{\isacharunderscore}{\kern0pt}ex{\isacharunderscore}{\kern0pt}id}{\isacharparenright}{\kern0pt}{\isacharparenright}{\kern0pt}\ {\isacharbrackleft}{\kern0pt}{\isacharbrackright}{\kern0pt}{\isacharparenright}{\kern0pt}\ {\isacharparenleft}{\kern0pt}\isactrlbold n\isavar{n}{\isacharparenright}{\kern0pt}{\isacharparenright}{\kern0pt}\ {\isacharequal}{\kern0pt}\ {\isacharparenleft}{\kern0pt}\isavar{n}\ {\isacharequal}{\kern0pt}\ {\isadigit{0}}{\isacharparenright}{\kern0pt}}%
}%
\SNIP{Hybrids-Paper-Statements:thm:ofam-def+1-0}{%
\isakeywordONE{thm}\isamarkupfalse%
\ ofam{\isacharunderscore}{\kern0pt}def%
\isanewline%
}%
\SNIP{Hybrids-Paper-Statements:thm:ofam-def+1-1}{%
\isa{\isaconst{ofam}\ \isavar{x}\ {\isasymequiv}\ \isactrlbold {\isasymlambda}\isaconst{cmp}\ \isaconst{sfiApp}\ \isactrlbold {\isasymcdot}\ {\isacharparenleft}{\kern0pt}\isactrlbold n{\isasymlangle}\isavar{x}{\isacharcomma}{\kern0pt}\isavar{x}{\isasymrangle}{\isacharparenright}{\kern0pt}\ \isactrlbold {\isasymcdot}\ \isactrlbold v\isactrlsub {\isadigit{0}}\ \isactrlbold {\isacharequal}{\kern0pt}\ \isactrlbold {\isadigit{0}}}%
}%
\SNIP{Hybrids-Paper-Statements:thm:ouniv-def+1-0}{%
\isakeywordONE{thm}\isamarkupfalse%
\ ouniv{\isacharunderscore}{\kern0pt}def%
\isanewline%
}%
\SNIP{Hybrids-Paper-Statements:thm:ouniv-def+1-1}{%
\isa{\isaconst{ouniv}\ \isavar{x}\ {\isasymequiv}\ \isactrlbold A\ \isactrlbold {\isasymcdot}\ \isaconst{ofam}\ \isavar{x}}%
}%
\SNIP{Hybrids-Paper-Statements:thm:rku-tab+1-0}{%
\isakeywordONE{thm}\isamarkupfalse%
\ rku{\isacharunderscore}{\kern0pt}tab%
\isanewline%
}%
\SNIP{Hybrids-Paper-Statements:thm:rku-tab+1-1}{%
\isa{\isaconst{sri{\isacharunderscore}{\kern0pt}ord}\ \isavar{sR}\ {\isasymLongrightarrow}\ \isaconst{sri{\isacharunderscore}{\kern0pt}tab}\ \isavar{slt}\ \isavar{sR}\ \isaconst{rku{\isacharunderscore}{\kern0pt}E}\ \isaconst{rku{\isacharunderscore}{\kern0pt}ar}\ \isaconst{rku{\isacharunderscore}{\kern0pt}lv}\ \isaconst{rku{\isacharunderscore}{\kern0pt}ante}}%
}%
\SNIP{Hybrids-Paper-Statements:thm:rku-tab-re+1-0}{%
\isakeywordONE{thm}\isamarkupfalse%
\ rku{\isacharunderscore}{\kern0pt}tab{\isacharunderscore}{\kern0pt}re%
\isanewline%
}%
\SNIP{Hybrids-Paper-Statements:thm:rku-tab-re+1-1}{%
\isa{\isaconst{sri{\isacharunderscore}{\kern0pt}ord}\ \isavar{sR}\ {\isasymLongrightarrow}\ \isaconst{sri{\isacharunderscore}{\kern0pt}tab{\isacharunderscore}{\kern0pt}re}\ \isavar{slt}\ \isavar{sR}\ \isaconst{rku{\isacharunderscore}{\kern0pt}E}\ \isaconst{rku{\isacharunderscore}{\kern0pt}ar}\ \isaconst{rku{\isacharunderscore}{\kern0pt}lv}\ \isaconst{rku{\isacharunderscore}{\kern0pt}ante}\ {\isacharparenleft}{\kern0pt}{\isasymlambda}\isabound{x}\ \isabound{y}{\isachardot}{\kern0pt}\ \isaconst{rku{\isacharunderscore}{\kern0pt}ar}\ \isabound{x}{\isacharparenright}{\kern0pt}\ {\isacharparenleft}{\kern0pt}{\isasymlambda}\isabound{x}\ \isabound{y}{\isachardot}{\kern0pt}\ {\isasymlbrace}\isaconst{rku{\isacharunderscore}{\kern0pt}ante}\ \isabound{x}\ {\isacharparenleft}{\kern0pt}\isaconst{decode}\ \isabound{y}{\isacharparenright}{\kern0pt}{\isasymrbrace}{\isacharparenright}{\kern0pt}}%
}%
\SNIP{Hybrids-Paper-Statements:thm:sri-halting-undecided-uniform+1-0}{%
\isakeywordONE{thm}\isamarkupfalse%
\ sri{\isacharunderscore}{\kern0pt}halting{\isacharunderscore}{\kern0pt}undecided{\isacharunderscore}{\kern0pt}uniform%
\isanewline%
}%
\SNIP{Hybrids-Paper-Statements:thm:sri-halting-undecided-uniform+1-1}{%
\isa{{\isasymexists}\isabound{x}{\isachardot}{\kern0pt}\ \isabound{x}\ {\isasymin}\ {\isacharminus}{\kern0pt}\ \isaconst{diagK}\ {\isasymand}\ {\isacharparenleft}{\kern0pt}{\isasymforall}\isabound{E}\ \isabound{ar}\ \isabound{lv}\ \isabound{ante}{\isachardot}{\kern0pt}\ \isaconst{sri{\isacharunderscore}{\kern0pt}tab{\isacharunderscore}{\kern0pt}lv}\ \isavar{slt}\ \isavar{sR}\ \isabound{E}\ \isabound{ar}\ \isabound{lv}\ \isabound{ante}\ {\isasymlongrightarrow}\ {\isasymnot}\ \isaconst{prf{\isacharunderscore}{\kern0pt}derives{\isachardot}{\kern0pt}entails}\ {\isacharparenleft}{\kern0pt}\isaconst{sri{\isacharunderscore}{\kern0pt}host{\isachardot}{\kern0pt}sri{\isacharunderscore}{\kern0pt}derives}\ \isabound{E}\ \isabound{ar}\ \isabound{ante}\ \isaconst{sri{\isacharunderscore}{\kern0pt}noX}\ {\isacharparenleft}{\kern0pt}{\isasymlambda}{\isacharunderscore}{\kern0pt}\ {\isacharunderscore}{\kern0pt}{\isachardot}{\kern0pt}\ {\isacharbrackleft}{\kern0pt}{\isacharbrackright}{\kern0pt}{\isacharparenright}{\kern0pt}{\isacharparenright}{\kern0pt}\ {\isasymemptyset}\ {\isacharparenleft}{\kern0pt}\isactrlbold A\ \isactrlbold {\isasymcdot}\ \isaconst{ofam}\ \isabound{x}{\isacharparenright}{\kern0pt}\ {\isasymand}\ {\isasymnot}\ \isaconst{prf{\isacharunderscore}{\kern0pt}derives{\isachardot}{\kern0pt}entails}\ {\isacharparenleft}{\kern0pt}\isaconst{sri{\isacharunderscore}{\kern0pt}host{\isachardot}{\kern0pt}sri{\isacharunderscore}{\kern0pt}derives}\ \isabound{E}\ \isabound{ar}\ \isabound{ante}\ \isaconst{sri{\isacharunderscore}{\kern0pt}noX}\ {\isacharparenleft}{\kern0pt}{\isasymlambda}{\isacharunderscore}{\kern0pt}\ {\isacharunderscore}{\kern0pt}{\isachardot}{\kern0pt}\ {\isacharbrackleft}{\kern0pt}{\isacharbrackright}{\kern0pt}{\isacharparenright}{\kern0pt}{\isacharparenright}{\kern0pt}\ {\isasymemptyset}\ {\isacharparenleft}{\kern0pt}\isactrlbold {\isasymnot}\isactrlbold A\ \isactrlbold {\isasymcdot}\ \isaconst{ofam}\ \isabound{x}{\isacharparenright}{\kern0pt}{\isacharparenright}{\kern0pt}}%
}%
\SNIP{Hybrids-Paper-Statements:thm:sri-no-ati-uniform+1-0}{%
\isakeywordONE{thm}\isamarkupfalse%
\ sri{\isacharunderscore}{\kern0pt}no{\isacharunderscore}{\kern0pt}ati{\isacharunderscore}{\kern0pt}uniform%
\isanewline%
}%
\SNIP{Hybrids-Paper-Statements:thm:sri-no-ati-uniform+1-1}{%
\isa{{\isasymexists}\isabound{x}{\isachardot}{\kern0pt}\ \isabound{x}\ {\isasymin}\ {\isacharminus}{\kern0pt}\ \isaconst{diagK}\ {\isasymand}\ {\isacharparenleft}{\kern0pt}{\isasymforall}\isabound{E}\ \isabound{ar}\ \isabound{lv}\ \isabound{ante}{\isachardot}{\kern0pt}\ \isaconst{sri{\isacharunderscore}{\kern0pt}tab{\isacharunderscore}{\kern0pt}lv}\ \isavar{slt}\ \isavar{sR}\ \isabound{E}\ \isabound{ar}\ \isabound{lv}\ \isabound{ante}\ {\isasymlongrightarrow}\ {\isasymnot}\ \isaconst{prf{\isacharunderscore}{\kern0pt}derives{\isachardot}{\kern0pt}entails}\ {\isacharparenleft}{\kern0pt}\isaconst{sri{\isacharunderscore}{\kern0pt}host{\isachardot}{\kern0pt}sri{\isacharunderscore}{\kern0pt}derives}\ \isabound{E}\ \isabound{ar}\ \isabound{ante}\ \isaconst{sri{\isacharunderscore}{\kern0pt}noX}\ {\isacharparenleft}{\kern0pt}{\isasymlambda}{\isacharunderscore}{\kern0pt}\ {\isacharunderscore}{\kern0pt}{\isachardot}{\kern0pt}\ {\isacharbrackleft}{\kern0pt}{\isacharbrackright}{\kern0pt}{\isacharparenright}{\kern0pt}{\isacharparenright}{\kern0pt}\ {\isasymemptyset}\ {\isacharparenleft}{\kern0pt}\isactrlbold A\ \isactrlbold {\isasymcdot}\ \isaconst{ofam}\ \isabound{x}\ \isactrlbold B{\isacharparenright}{\kern0pt}{\isacharparenright}{\kern0pt}}%
}%
\SNIP{Hybrids-Paper-Statements:thm:sri-ati-not-admissible+1-0}{%
\isakeywordONE{thm}\isamarkupfalse%
\ sri{\isacharunderscore}{\kern0pt}ati{\isacharunderscore}{\kern0pt}not{\isacharunderscore}{\kern0pt}admissible%
\isanewline%
}%
\SNIP{Hybrids-Paper-Statements:thm:sri-ati-not-admissible+1-1}{%
\isa{\isaconst{sri{\isacharunderscore}{\kern0pt}tab{\isacharunderscore}{\kern0pt}lv}\ \isavar{slt}\ \isavar{sR}\ \isavar{E}\ \isavar{ar}\ \isavar{lv}\ \isavar{ante}\ {\isasymLongrightarrow}\ {\isasymnot}\ {\isacharparenleft}{\kern0pt}{\isasymforall}\isabound{{\isasymGamma}}\ \isabound{u}{\isachardot}{\kern0pt}\ \isaconst{prf{\isacharunderscore}{\kern0pt}derives{\isachardot}{\kern0pt}entails}\ {\isacharparenleft}{\kern0pt}\isaconst{sri{\isacharunderscore}{\kern0pt}host{\isachardot}{\kern0pt}sri{\isacharunderscore}{\kern0pt}derives}\ \isavar{E}\ \isavar{ar}\ \isavar{ante}\ \isaconst{sri{\isacharunderscore}{\kern0pt}noX}\ {\isacharparenleft}{\kern0pt}{\isasymlambda}{\isacharunderscore}{\kern0pt}\ {\isacharunderscore}{\kern0pt}{\isachardot}{\kern0pt}\ {\isacharbrackleft}{\kern0pt}{\isacharbrackright}{\kern0pt}{\isacharparenright}{\kern0pt}{\isacharparenright}{\kern0pt}\ \isabound{{\isasymGamma}}\ {\isacharparenleft}{\kern0pt}\isactrlbold A\ \isactrlbold {\isasymcdot}\ {\isacharparenleft}{\kern0pt}\isactrlbold {\isasymlambda}{\isacharparenleft}{\kern0pt}{\isacharparenleft}{\kern0pt}{\isasymupharpoonleft}\isabound{u}{\isacharparenright}{\kern0pt}\ \isactrlbold {\isasymcdot}\ \isactrlbold v\isactrlsub {\isadigit{0}}\ \isactrlbold B{\isacharparenright}{\kern0pt}{\isacharparenright}{\kern0pt}{\isacharparenright}{\kern0pt}\ {\isasymlongrightarrow}\ \isaconst{prf{\isacharunderscore}{\kern0pt}derives{\isachardot}{\kern0pt}entails}\ {\isacharparenleft}{\kern0pt}\isaconst{sri{\isacharunderscore}{\kern0pt}host{\isachardot}{\kern0pt}sri{\isacharunderscore}{\kern0pt}derives}\ \isavar{E}\ \isavar{ar}\ \isavar{ante}\ \isaconst{sri{\isacharunderscore}{\kern0pt}noX}\ {\isacharparenleft}{\kern0pt}{\isasymlambda}{\isacharunderscore}{\kern0pt}\ {\isacharunderscore}{\kern0pt}{\isachardot}{\kern0pt}\ {\isacharbrackleft}{\kern0pt}{\isacharbrackright}{\kern0pt}{\isacharparenright}{\kern0pt}{\isacharparenright}{\kern0pt}\ \isabound{{\isasymGamma}}\ {\isacharparenleft}{\kern0pt}\isactrlbold A\ \isactrlbold {\isasymcdot}\ \isabound{u}\ \isactrlbold B{\isacharparenright}{\kern0pt}{\isacharparenright}{\kern0pt}}%
}%
\SNIP{Hybrids-Paper-Statements:thm:grk-no-ati+1-0}{%
\isakeywordONE{thm}\isamarkupfalse%
\ grk{\isacharunderscore}{\kern0pt}no{\isacharunderscore}{\kern0pt}ati%
\isanewline%
}%
\SNIP{Hybrids-Paper-Statements:thm:grk-no-ati+1-1}{%
\isa{{\isasymexists}\isabound{x}{\isachardot}{\kern0pt}\ \isabound{x}\ {\isasymin}\ {\isacharminus}{\kern0pt}\ \isaconst{diagK}\ {\isasymand}\ {\isasymnot}\ \isaconst{grk{\isacharunderscore}{\kern0pt}ent}\ {\isacharbraceleft}{\kern0pt}{\isacharbar}{\kern0pt}{\isacharbar}{\kern0pt}{\isacharbraceright}{\kern0pt}\ {\isacharparenleft}{\kern0pt}\isactrlbold A\ \isactrlbold {\isasymcdot}\ \isaconst{ofam}\ \isabound{x}\ \isactrlbold B{\isacharparenright}{\kern0pt}}%
}%
\SNIP{Hybrids-Paper-Statements:thm:grk-ati-not-admissible+1-0}{%
\isakeywordONE{thm}\isamarkupfalse%
\ grk{\isacharunderscore}{\kern0pt}ati{\isacharunderscore}{\kern0pt}not{\isacharunderscore}{\kern0pt}admissible%
\isanewline%
}%
\SNIP{Hybrids-Paper-Statements:thm:grk-ati-not-admissible+1-1}{%
\isa{{\isasymnot}\ {\isacharparenleft}{\kern0pt}{\isasymforall}\isabound{{\isasymGamma}}\ \isabound{u}{\isachardot}{\kern0pt}\ \isaconst{grk{\isacharunderscore}{\kern0pt}ent}\ \isabound{{\isasymGamma}}\ {\isacharparenleft}{\kern0pt}\isactrlbold A\ \isactrlbold {\isasymcdot}\ {\isacharparenleft}{\kern0pt}\isactrlbold {\isasymlambda}{\isacharparenleft}{\kern0pt}{\isacharparenleft}{\kern0pt}{\isasymupharpoonleft}\isabound{u}{\isacharparenright}{\kern0pt}\ \isactrlbold {\isasymcdot}\ \isactrlbold v\isactrlsub {\isadigit{0}}\ \isactrlbold B{\isacharparenright}{\kern0pt}{\isacharparenright}{\kern0pt}{\isacharparenright}{\kern0pt}\ {\isasymlongrightarrow}\ \isaconst{grk{\isacharunderscore}{\kern0pt}ent}\ \isabound{{\isasymGamma}}\ {\isacharparenleft}{\kern0pt}\isactrlbold A\ \isactrlbold {\isasymcdot}\ \isabound{u}\ \isactrlbold B{\isacharparenright}{\kern0pt}{\isacharparenright}{\kern0pt}}%
}%
\SNIP{Hybrids-Paper-Statements:thm:grk-tab-re+1-0}{%
\isakeywordONE{thm}\isamarkupfalse%
\ grk{\isacharunderscore}{\kern0pt}tab{\isacharunderscore}{\kern0pt}re%
\isanewline%
}%
\SNIP{Hybrids-Paper-Statements:thm:grk-tab-re+1-1}{%
\isa{\isaconst{sri{\isacharunderscore}{\kern0pt}ord}\ \isavar{sR}\ {\isasymLongrightarrow}\ \isaconst{sri{\isacharunderscore}{\kern0pt}tab{\isacharunderscore}{\kern0pt}re}\ \isavar{slt}\ \isavar{sR}\ \isaconst{grk{\isacharunderscore}{\kern0pt}E}\ \isaconst{grk{\isacharunderscore}{\kern0pt}ar}\ \isaconst{grk{\isacharunderscore}{\kern0pt}lv}\ \isaconst{grk{\isacharunderscore}{\kern0pt}ante}\ \isaconst{grk{\isacharunderscore}{\kern0pt}arC}\ \isaconst{grk{\isacharunderscore}{\kern0pt}anteC}}%
}%
\SNIP{Hybrids-Paper-Statements:thm:n2pr-grk-der+1-0}{%
\isakeywordONE{thm}\isamarkupfalse%
\ n{\isadigit{2}}pr{\isacharunderscore}{\kern0pt}grk{\isacharunderscore}{\kern0pt}der%
\isanewline%
}%
\SNIP{Hybrids-Paper-Statements:thm:n2pr-grk-der+1-1}{%
\isa{\isaconst{n{\isadigit{2}}pr}\ {\isacharparenleft}{\kern0pt}{\isasymlambda}\isabound{x}\ \isabound{y}{\isachardot}{\kern0pt}\ {\isasymlbrace}\isaconst{try{\isacharunderscore}{\kern0pt}rule}\ \isaconst{grk{\isacharunderscore}{\kern0pt}der}\ \isabound{x}\ \isabound{y}{\isasymrbrace}{\isacharparenright}{\kern0pt}}%
}%
\SNIP{Hybrids-Paper-Statements:thm:grk-entails-re+1-0}{%
\isakeywordONE{thm}\isamarkupfalse%
\ grk{\isacharunderscore}{\kern0pt}entails{\isacharunderscore}{\kern0pt}re%
\isanewline%
}%
\SNIP{Hybrids-Paper-Statements:thm:grk-entails-re+1-1}{%
\isa{\isaconst{renp}\ {\isacharparenleft}{\kern0pt}{\isasymlambda}\isabound{z}{\isachardot}{\kern0pt}\ \isaconst{grk{\isacharunderscore}{\kern0pt}ent}\ {\isacharparenleft}{\kern0pt}\isaconst{decode}\ {\isacharparenleft}{\kern0pt}\isaconst{cpx}\ \isabound{z}{\isacharparenright}{\kern0pt}{\isacharparenright}{\kern0pt}\ {\isacharparenleft}{\kern0pt}\isaconst{decode}\ {\isacharparenleft}{\kern0pt}\isaconst{cpy}\ \isabound{z}{\isacharparenright}{\kern0pt}{\isacharparenright}{\kern0pt}{\isacharparenright}{\kern0pt}}%
}%
\SNIP{Hybrids-Paper-Statements:thm:grk-re-not-recs+1-0}{%
\isakeywordONE{thm}\isamarkupfalse%
\ grk{\isacharunderscore}{\kern0pt}re{\isacharunderscore}{\kern0pt}not{\isacharunderscore}{\kern0pt}recs%
\isanewline%
}%
\SNIP{Hybrids-Paper-Statements:thm:grk-re-not-recs+1-1}{%
\isa{\isaconst{renp}\ {\isacharparenleft}{\kern0pt}{\isasymlambda}\isabound{z}{\isachardot}{\kern0pt}\ \isaconst{grk{\isacharunderscore}{\kern0pt}ent}\ {\isacharparenleft}{\kern0pt}\isaconst{decode}\ {\isacharparenleft}{\kern0pt}\isaconst{cpx}\ \isabound{z}{\isacharparenright}{\kern0pt}{\isacharparenright}{\kern0pt}\ {\isacharparenleft}{\kern0pt}\isaconst{decode}\ {\isacharparenleft}{\kern0pt}\isaconst{cpy}\ \isabound{z}{\isacharparenright}{\kern0pt}{\isacharparenright}{\kern0pt}{\isacharparenright}{\kern0pt}\ {\isasymand}\ {\isasymnot}\ \isaconst{recs}\ {\isacharbraceleft}{\kern0pt}\isabound{k}{\isachardot}{\kern0pt}\ \isaconst{grk{\isacharunderscore}{\kern0pt}ent}\ {\isasymemptyset}\ {\isacharparenleft}{\kern0pt}\isaconst{decode}\ \isabound{k}{\isacharparenright}{\kern0pt}{\isacharbraceright}{\kern0pt}}%
}%
\SNIP{Hybrids-Paper-Statements:thm:sri-noX-not-recs+1-0}{%
\isakeywordONE{thm}\isamarkupfalse%
\ sri{\isacharunderscore}{\kern0pt}noX{\isacharunderscore}{\kern0pt}not{\isacharunderscore}{\kern0pt}recs%
\isanewline%
}%
\SNIP{Hybrids-Paper-Statements:thm:sri-noX-not-recs+1-1}{%
\isa{{\isasymlbrakk}\isaconst{sri{\isacharunderscore}{\kern0pt}tab}\ \isavar{slt}\ \isavar{sR}\ \isavar{E}\ \isavar{ar}\ \isavar{lv}\ \isavar{ante}{\isacharsemicolon}{\kern0pt}\ \isaconst{sri{\isacharunderscore}{\kern0pt}ordv}\ \isavar{slt}\ \isavar{sR}{\isasymrbrakk}\ {\isasymLongrightarrow}\ {\isasymnot}\ \isaconst{recs}\ {\isacharbraceleft}{\kern0pt}\isabound{k}{\isachardot}{\kern0pt}\ \isaconst{prf{\isacharunderscore}{\kern0pt}derives{\isachardot}{\kern0pt}entails}\ {\isacharparenleft}{\kern0pt}\isaconst{sri{\isacharunderscore}{\kern0pt}host{\isachardot}{\kern0pt}sri{\isacharunderscore}{\kern0pt}derives}\ \isavar{E}\ \isavar{ar}\ \isavar{ante}\ \isaconst{sri{\isacharunderscore}{\kern0pt}noX}\ {\isacharparenleft}{\kern0pt}{\isasymlambda}{\isacharunderscore}{\kern0pt}\ {\isacharunderscore}{\kern0pt}{\isachardot}{\kern0pt}\ {\isacharbrackleft}{\kern0pt}{\isacharbrackright}{\kern0pt}{\isacharparenright}{\kern0pt}{\isacharparenright}{\kern0pt}\ {\isasymemptyset}\ {\isacharparenleft}{\kern0pt}\isaconst{decode}\ \isabound{k}{\isacharparenright}{\kern0pt}{\isacharbraceright}{\kern0pt}}%
}%
\SNIP{Hybrids-Paper-Statements:thm:grk-not-recs+1-0}{%
\isakeywordONE{thm}\isamarkupfalse%
\ grk{\isacharunderscore}{\kern0pt}not{\isacharunderscore}{\kern0pt}recs%
\isanewline%
}%
\SNIP{Hybrids-Paper-Statements:thm:grk-not-recs+1-1}{%
\isa{{\isasymnot}\ \isaconst{recs}\ {\isacharbraceleft}{\kern0pt}\isabound{k}{\isachardot}{\kern0pt}\ \isaconst{grk{\isacharunderscore}{\kern0pt}ent}\ {\isasymemptyset}\ {\isacharparenleft}{\kern0pt}\isaconst{decode}\ \isabound{k}{\isacharparenright}{\kern0pt}{\isacharbraceright}{\kern0pt}}%
}%
\SNIP{Hybrids-Paper-Statements:thm:rku-soundT+1-0}{%
\isakeywordONE{thm}\isamarkupfalse%
\ rku{\isacharunderscore}{\kern0pt}soundT%
\isanewline%
}%
\SNIP{Hybrids-Paper-Statements:thm:rku-soundT+1-1}{%
\isa{{\isasymlbrakk}\isaconst{gml{\isacharunderscore}{\kern0pt}der}\ \isavar{J}{\isacharsemicolon}{\kern0pt}\ \isaconst{gms{\isacharunderscore}{\kern0pt}gml{\isacharunderscore}{\kern0pt}vctx}\ {\isacharparenleft}{\kern0pt}\isaconst{gms{\isacharunderscore}{\kern0pt}gml{\isacharunderscore}{\kern0pt}ctx}\ \isavar{J}{\isacharparenright}{\kern0pt}{\isasymrbrakk}\ {\isasymLongrightarrow}\ \isaconst{rim{\isacharunderscore}{\kern0pt}host{\isachardot}{\kern0pt}rim{\isacharunderscore}{\kern0pt}holds}\ {\isacharparenleft}{\kern0pt}\isaconst{prf{\isacharunderscore}{\kern0pt}derives{\isachardot}{\kern0pt}entails}\ {\isacharparenleft}{\kern0pt}\isaconst{sri{\isacharunderscore}{\kern0pt}host{\isachardot}{\kern0pt}sri{\isacharunderscore}{\kern0pt}derives}\ \isaconst{rku{\isacharunderscore}{\kern0pt}E}\ \isaconst{rku{\isacharunderscore}{\kern0pt}ar}\ \isaconst{rku{\isacharunderscore}{\kern0pt}ante}\ \isaconst{sri{\isacharunderscore}{\kern0pt}noX}\ {\isacharparenleft}{\kern0pt}{\isasymlambda}{\isacharunderscore}{\kern0pt}\ {\isacharunderscore}{\kern0pt}{\isachardot}{\kern0pt}\ {\isacharbrackleft}{\kern0pt}{\isacharbrackright}{\kern0pt}{\isacharparenright}{\kern0pt}{\isacharparenright}{\kern0pt}{\isacharparenright}{\kern0pt}\ {\isacharparenleft}{\kern0pt}{\isasymlambda}{\isacharunderscore}{\kern0pt}{\isachardot}{\kern0pt}\ \isaconst{True}{\isacharparenright}{\kern0pt}\ \isaconst{rku{\isacharunderscore}{\kern0pt}impU}\ \isavar{J}}%
}%
\SNIP{Hybrids-Paper-Statements:thm:grk-total-fun-all+1-0}{%
\isakeywordONE{thm}\isamarkupfalse%
\ grk{\isacharunderscore}{\kern0pt}total{\isacharunderscore}{\kern0pt}fun{\isacharunderscore}{\kern0pt}all%
\isanewline%
}%
\SNIP{Hybrids-Paper-Statements:thm:grk-total-fun-all+1-1}{%
\isa{\isaconst{gml{\isacharunderscore}{\kern0pt}der}\ {\isacharparenleft}{\kern0pt}\isaconst{JEl}\ {\isacharbrackleft}{\kern0pt}{\isacharbrackright}{\kern0pt}\ \isavar{f}\ \isaconst{gpg{\isacharunderscore}{\kern0pt}ctl{\isacharunderscore}{\kern0pt}PiNN}{\isacharparenright}{\kern0pt}\ {\isasymLongrightarrow}\ \isaconst{grk{\isacharunderscore}{\kern0pt}ent}\ {\isasymemptyset}\ {\isacharparenleft}{\kern0pt}\isactrlbold A\ \isactrlbold {\isasymcdot}\ {\isacharparenleft}{\kern0pt}\isactrlbold {\isasymlambda}\isaconst{dper}\ \isaconst{DN}\ {\isacharparenleft}{\kern0pt}\isaconst{cmApp}\ {\isacharparenleft}{\kern0pt}\isaconst{gmkC}\ {\isacharparenleft}{\kern0pt}\isaconst{gms{\isacharunderscore}{\kern0pt}erO}\ \isavar{f}{\isacharparenright}{\kern0pt}\ {\isacharbrackleft}{\kern0pt}{\isacharbrackright}{\kern0pt}{\isacharparenright}{\kern0pt}\ {\isacharparenleft}{\kern0pt}\isaconst{cmNum}\ \isactrlbold v\isactrlsub {\isadigit{0}}{\isacharparenright}{\kern0pt}{\isacharparenright}{\kern0pt}\ {\isacharparenleft}{\kern0pt}\isaconst{cmApp}\ {\isacharparenleft}{\kern0pt}\isaconst{gmkC}\ {\isacharparenleft}{\kern0pt}\isaconst{gms{\isacharunderscore}{\kern0pt}erO}\ \isavar{f}{\isacharparenright}{\kern0pt}\ {\isacharbrackleft}{\kern0pt}{\isacharbrackright}{\kern0pt}{\isacharparenright}{\kern0pt}\ {\isacharparenleft}{\kern0pt}\isaconst{cmNum}\ \isactrlbold v\isactrlsub {\isadigit{0}}{\isacharparenright}{\kern0pt}{\isacharparenright}{\kern0pt}{\isacharparenright}{\kern0pt}{\isacharparenright}{\kern0pt}}%
}%
\SNIP{Hybrids-Paper-Statements:thm:grk-total-fun-all-wft+1-0}{%
\isakeywordONE{thm}\isamarkupfalse%
\ grk{\isacharunderscore}{\kern0pt}total{\isacharunderscore}{\kern0pt}fun{\isacharunderscore}{\kern0pt}all{\isacharunderscore}{\kern0pt}wft%
\isanewline%
}%
\SNIP{Hybrids-Paper-Statements:thm:grk-total-fun-all-wft+1-1}{%
\isa{\isaconst{wft}\ {\isacharparenleft}{\kern0pt}\isactrlbold A\ \isactrlbold {\isasymcdot}\ {\isacharparenleft}{\kern0pt}\isactrlbold {\isasymlambda}\isaconst{dper}\ \isaconst{DN}\ {\isacharparenleft}{\kern0pt}\isaconst{cmApp}\ {\isacharparenleft}{\kern0pt}\isaconst{gmkC}\ \isavar{t}\ {\isacharbrackleft}{\kern0pt}{\isacharbrackright}{\kern0pt}{\isacharparenright}{\kern0pt}\ {\isacharparenleft}{\kern0pt}\isaconst{cmNum}\ \isactrlbold v\isactrlsub {\isadigit{0}}{\isacharparenright}{\kern0pt}{\isacharparenright}{\kern0pt}\ {\isacharparenleft}{\kern0pt}\isaconst{cmApp}\ {\isacharparenleft}{\kern0pt}\isaconst{gmkC}\ \isavar{t}\ {\isacharbrackleft}{\kern0pt}{\isacharbrackright}{\kern0pt}{\isacharparenright}{\kern0pt}\ {\isacharparenleft}{\kern0pt}\isaconst{cmNum}\ \isactrlbold v\isactrlsub {\isadigit{0}}{\isacharparenright}{\kern0pt}{\isacharparenright}{\kern0pt}{\isacharparenright}{\kern0pt}{\isacharparenright}{\kern0pt}}%
}%
\SNIP{Hybrids-Paper-Statements:thm:rsx-T-A+1-0}{%
\isakeywordONE{thm}\isamarkupfalse%
\ rsx{\isacharunderscore}{\kern0pt}T{\isacharunderscore}{\kern0pt}A%
\isanewline%
}%
\SNIP{Hybrids-Paper-Statements:thm:rsx-T-A+1-1}{%
\isa{\isavar{x}\ {\isasymin}\ \isaconst{rsxA}\ {\isasymLongrightarrow}\ {\isasymemptyset}\ {\isasymturnstile}\ \isaconst{rsxT}\ \isavar{x}}%
}%
\SNIP{Hybrids-Paper-Statements:thm:rsx-T-B+1-0}{%
\isakeywordONE{thm}\isamarkupfalse%
\ rsx{\isacharunderscore}{\kern0pt}T{\isacharunderscore}{\kern0pt}B%
\isanewline%
}%
\SNIP{Hybrids-Paper-Statements:thm:rsx-T-B+1-1}{%
\isa{\isavar{x}\ {\isasymin}\ \isaconst{rsxB}\ {\isasymLongrightarrow}\ {\isasymemptyset}\ {\isasymturnstile}\ \isactrlbold {\isasymnot}\isaconst{rsxT}\ \isavar{x}}%
}%
\SNIP{Hybrids-Paper-Statements:thm:rga-rosser-nonrec+1-0}{%
\isakeywordONE{thm}\isamarkupfalse%
\ rga{\isacharunderscore}{\kern0pt}rosser{\isacharunderscore}{\kern0pt}nonrec%
\isanewline%
}%
\SNIP{Hybrids-Paper-Statements:thm:rga-rosser-nonrec+1-1}{%
\isa{{\isasymlbrakk}{\isasymforall}\isabound{x}{\isasymin}\isaconst{rsxA}{\isachardot}{\kern0pt}\ {\isasymlbrace}\isaconst{rsxT}\ \isabound{x}{\isasymrbrace}\ {\isasymin}\ \isavar{S}{\isacharsemicolon}{\kern0pt}\ {\isasymforall}\isabound{x}{\isasymin}\isaconst{rsxB}{\isachardot}{\kern0pt}\ {\isasymlbrace}\isactrlbold {\isasymnot}\isaconst{rsxT}\ \isabound{x}{\isasymrbrace}\ {\isasymin}\ \isavar{S}{\isacharsemicolon}{\kern0pt}\ {\isasymforall}\isabound{c}{\isachardot}{\kern0pt}\ {\isasymnot}\ {\isacharparenleft}{\kern0pt}{\isasymlbrace}\isabound{c}{\isasymrbrace}\ {\isasymin}\ \isavar{S}\ {\isasymand}\ {\isasymlbrace}\isactrlbold {\isasymnot}\isabound{c}{\isasymrbrace}\ {\isasymin}\ \isavar{S}{\isacharparenright}{\kern0pt}{\isasymrbrakk}\ {\isasymLongrightarrow}\ {\isasymnot}\ \isaconst{recs}\ \isavar{S}}%
}%
\SNIP{Hybrids-Paper-Statements:thm:rga-rosser-nonrec-ent+1-0}{%
\isakeywordONE{thm}\isamarkupfalse%
\ rga{\isacharunderscore}{\kern0pt}rosser{\isacharunderscore}{\kern0pt}nonrec{\isacharunderscore}{\kern0pt}ent%
\isanewline%
}%
\SNIP{Hybrids-Paper-Statements:thm:rga-rosser-nonrec-ent+1-1}{%
\isa{{\isasymlbrakk}{\isasymAnd}\isabound{c}{\isachardot}{\kern0pt}\ {\isasymemptyset}\ {\isasymturnstile}\ \isabound{c}\ {\isasymLongrightarrow}\ \isavar{Ent}\ \isabound{c}{\isacharsemicolon}{\kern0pt}\ {\isasymAnd}\isabound{c}{\isachardot}{\kern0pt}\ {\isasymnot}\ {\isacharparenleft}{\kern0pt}\isavar{Ent}\ \isabound{c}\ {\isasymand}\ \isavar{Ent}\ {\isacharparenleft}{\kern0pt}\isactrlbold {\isasymnot}\isabound{c}{\isacharparenright}{\kern0pt}{\isacharparenright}{\kern0pt}{\isasymrbrakk}\ {\isasymLongrightarrow}\ {\isasymnot}\ \isaconst{recs}\ {\isacharbraceleft}{\kern0pt}{\isasymlbrace}\isabound{c}{\isasymrbrace}\ {\isacharbar}{\kern0pt}\isabound{c}{\isachardot}{\kern0pt}\ \isavar{Ent}\ \isabound{c}{\isacharbraceright}{\kern0pt}}%
}%
\SNIP{Hybrids-Paper-Statements:thm:rga-rosser-nonrec-ent-closed+1-0}{%
\isakeywordONE{thm}\isamarkupfalse%
\ rga{\isacharunderscore}{\kern0pt}rosser{\isacharunderscore}{\kern0pt}nonrec{\isacharunderscore}{\kern0pt}ent{\isacharunderscore}{\kern0pt}closed%
\isanewline%
}%
\SNIP{Hybrids-Paper-Statements:thm:rga-rosser-nonrec-ent-closed+1-1}{%
\isa{{\isasymlbrakk}{\isasymAnd}\isabound{c}{\isachardot}{\kern0pt}\ {\isasymlbrakk}\isaconst{Syntax{\isacharunderscore}{\kern0pt}Term{\isachardot}{\kern0pt}closed}\ \isabound{c}{\isacharsemicolon}{\kern0pt}\ \isaconst{wft}\ \isabound{c}{\isacharsemicolon}{\kern0pt}\ {\isasymemptyset}\ {\isasymturnstile}\ \isabound{c}{\isasymrbrakk}\ {\isasymLongrightarrow}\ \isavar{Ent}\ \isabound{c}{\isacharsemicolon}{\kern0pt}\ {\isasymAnd}\isabound{c}{\isachardot}{\kern0pt}\ {\isasymnot}\ {\isacharparenleft}{\kern0pt}\isavar{Ent}\ \isabound{c}\ {\isasymand}\ \isavar{Ent}\ {\isacharparenleft}{\kern0pt}\isactrlbold {\isasymnot}\isabound{c}{\isacharparenright}{\kern0pt}{\isacharparenright}{\kern0pt}{\isasymrbrakk}\ {\isasymLongrightarrow}\ {\isasymnot}\ \isaconst{recs}\ {\isacharbraceleft}{\kern0pt}{\isasymlbrace}\isabound{c}{\isasymrbrace}\ {\isacharbar}{\kern0pt}\isabound{c}{\isachardot}{\kern0pt}\ \isavar{Ent}\ \isabound{c}{\isacharbraceright}{\kern0pt}}%
}%
\SNIP{Hybrids-Paper-Statements:thm:rga-thm-nonrec+1-0}{%
\isakeywordONE{thm}\isamarkupfalse%
\ rga{\isacharunderscore}{\kern0pt}thm{\isacharunderscore}{\kern0pt}nonrec%
\isanewline%
}%
\SNIP{Hybrids-Paper-Statements:thm:rga-thm-nonrec+1-1}{%
\isa{{\isasymnot}\ \isaconst{recs}\ {\isacharbraceleft}{\kern0pt}{\isasymlbrace}\isabound{c}{\isasymrbrace}\ {\isacharbar}{\kern0pt}\isabound{c}{\isachardot}{\kern0pt}\ {\isasymemptyset}\ {\isasymturnstile}\ \isabound{c}{\isacharbraceright}{\kern0pt}}%
}%
\SNIP{Hybrids-Paper-Statements:thm:sri-noX-rosser-not-recs+1-0}{%
\isakeywordONE{thm}\isamarkupfalse%
\ sri{\isacharunderscore}{\kern0pt}noX{\isacharunderscore}{\kern0pt}rosser{\isacharunderscore}{\kern0pt}not{\isacharunderscore}{\kern0pt}recs%
\isanewline%
}%
\SNIP{Hybrids-Paper-Statements:thm:sri-noX-rosser-not-recs+1-1}{%
\isa{{\isasymlbrakk}\isaconst{sri{\isacharunderscore}{\kern0pt}tab}\ \isavar{slt}\ \isavar{sR}\ \isavar{E}\ \isavar{ar}\ \isavar{lv}\ \isavar{ante}{\isacharsemicolon}{\kern0pt}\ \isaconst{sri{\isacharunderscore}{\kern0pt}ordv}\ \isavar{slt}\ \isavar{sR}{\isasymrbrakk}\ {\isasymLongrightarrow}\ {\isasymnot}\ \isaconst{recs}\ {\isacharbraceleft}{\kern0pt}{\isasymlbrace}\isabound{c}{\isasymrbrace}\ {\isacharbar}{\kern0pt}\isabound{c}{\isachardot}{\kern0pt}\ \isaconst{prf{\isacharunderscore}{\kern0pt}derives{\isachardot}{\kern0pt}entails}\ {\isacharparenleft}{\kern0pt}\isaconst{sri{\isacharunderscore}{\kern0pt}host{\isachardot}{\kern0pt}sri{\isacharunderscore}{\kern0pt}derives}\ \isavar{E}\ \isavar{ar}\ \isavar{ante}\ \isaconst{sri{\isacharunderscore}{\kern0pt}noX}\ {\isacharparenleft}{\kern0pt}{\isasymlambda}{\isacharunderscore}{\kern0pt}\ {\isacharunderscore}{\kern0pt}{\isachardot}{\kern0pt}\ {\isacharbrackleft}{\kern0pt}{\isacharbrackright}{\kern0pt}{\isacharparenright}{\kern0pt}{\isacharparenright}{\kern0pt}\ {\isasymemptyset}\ \isabound{c}{\isacharbraceright}{\kern0pt}}%
}%
\SNIP{Hybrids-Paper-Statements:thm:rku-rosser-not-recs+1-0}{%
\isakeywordONE{thm}\isamarkupfalse%
\ rku{\isacharunderscore}{\kern0pt}rosser{\isacharunderscore}{\kern0pt}not{\isacharunderscore}{\kern0pt}recs%
\isanewline%
}%
\SNIP{Hybrids-Paper-Statements:thm:rku-rosser-not-recs+1-1}{%
\isa{{\isasymnot}\ \isaconst{recs}\ {\isacharbraceleft}{\kern0pt}{\isasymlbrace}\isabound{c}{\isasymrbrace}\ {\isacharbar}{\kern0pt}\isabound{c}{\isachardot}{\kern0pt}\ \isaconst{prf{\isacharunderscore}{\kern0pt}derives{\isachardot}{\kern0pt}entails}\ {\isacharparenleft}{\kern0pt}\isaconst{sri{\isacharunderscore}{\kern0pt}host{\isachardot}{\kern0pt}sri{\isacharunderscore}{\kern0pt}derives}\ \isaconst{rku{\isacharunderscore}{\kern0pt}E}\ \isaconst{rku{\isacharunderscore}{\kern0pt}ar}\ \isaconst{rku{\isacharunderscore}{\kern0pt}ante}\ \isaconst{sri{\isacharunderscore}{\kern0pt}noX}\ {\isacharparenleft}{\kern0pt}{\isasymlambda}{\isacharunderscore}{\kern0pt}\ {\isacharunderscore}{\kern0pt}{\isachardot}{\kern0pt}\ {\isacharbrackleft}{\kern0pt}{\isacharbrackright}{\kern0pt}{\isacharparenright}{\kern0pt}{\isacharparenright}{\kern0pt}\ {\isasymemptyset}\ \isabound{c}{\isacharbraceright}{\kern0pt}}%
}%
\SNIP{Hybrids-Paper-Statements:thm:grk-rosser-not-recs+1-0}{%
\isakeywordONE{thm}\isamarkupfalse%
\ grk{\isacharunderscore}{\kern0pt}rosser{\isacharunderscore}{\kern0pt}not{\isacharunderscore}{\kern0pt}recs%
\isanewline%
}%
\SNIP{Hybrids-Paper-Statements:thm:grk-rosser-not-recs+1-1}{%
\isa{{\isasymnot}\ \isaconst{recs}\ {\isacharbraceleft}{\kern0pt}{\isasymlbrace}\isabound{c}{\isasymrbrace}\ {\isacharbar}{\kern0pt}\isabound{c}{\isachardot}{\kern0pt}\ \isaconst{grk{\isacharunderscore}{\kern0pt}ent}\ {\isasymemptyset}\ \isabound{c}{\isacharbraceright}{\kern0pt}}%
}%
\SNIP{Hybrids-Paper-Statements:thm:sri-gd+1-0}{%
\isakeywordONE{thm}\isamarkupfalse%
\ sri{\isacharunderscore}{\kern0pt}gd{\isachardot}{\kern0pt}intros%
\isanewline%
}%
\SNIP{Hybrids-Paper-Statements:thm:sri-gd+1-1}{%
\isa{\isaconst{sri{\isacharunderscore}{\kern0pt}gd}\ \isavar{slt}\ \isavar{sR}\ \isavar{E}\ \isavar{rk}\ \isavar{ar}\ \isavar{r{\isadigit{0}}{\isachardot}{\kern0pt}{\isadigit{0}}}\ \isavar{{\isasymbeta}}\ \isavar{N}\ \isavar{M}\ {\isacharparenleft}{\kern0pt}\isaconst{trmVar}\ \isavar{x}{\isacharparenright}{\kern0pt}\isasep\isanewline%
}%
\SNIP{Hybrids-Paper-Statements:thm:sri-gd+1-2}{%
{\isasymlbrakk}\isavar{op}\ {\isasymin}\ \isavar{E}\ {\isasymlongrightarrow}\ \isavar{rk}\ \isavar{op}\ {\isacharless}{\kern0pt}\ \isavar{r{\isadigit{0}}{\isachardot}{\kern0pt}{\isadigit{0}}}{\isacharsemicolon}{\kern0pt}\ {\isasymforall}\isabound{t}{\isasymin}\isaconst{set}\ \isavar{ts}{\isachardot}{\kern0pt}\ \isaconst{sri{\isacharunderscore}{\kern0pt}gd}\ \isavar{slt}\ \isavar{sR}\ \isavar{E}\ \isavar{rk}\ \isavar{ar}\ \isavar{r{\isadigit{0}}{\isachardot}{\kern0pt}{\isadigit{0}}}\ \isavar{{\isasymbeta}}\ {\isacharparenleft}{\kern0pt}\isaconst{sri{\isacharunderscore}{\kern0pt}shs}\ \isavar{nb}\ \isavar{N}{\isacharparenright}{\kern0pt}\ {\isacharparenleft}{\kern0pt}\isaconst{sri{\isacharunderscore}{\kern0pt}shs}\ \isavar{nb}\ \isavar{M}{\isacharparenright}{\kern0pt}\ \isabound{t}{\isasymrbrakk}\ {\isasymLongrightarrow}\ \isaconst{sri{\isacharunderscore}{\kern0pt}gd}\ \isavar{slt}\ \isavar{sR}\ \isavar{E}\ \isavar{rk}\ \isavar{ar}\ \isavar{r{\isadigit{0}}{\isachardot}{\kern0pt}{\isadigit{0}}}\ \isavar{{\isasymbeta}}\ \isavar{N}\ \isavar{M}\ {\isacharparenleft}{\kern0pt}\isaconst{trmOpr}\ \isavar{op}\ \isavar{nb}\ \isavar{ts}{\isacharparenright}{\kern0pt}\isasep\isanewline%
}%
\SNIP{Hybrids-Paper-Statements:thm:sri-gd+1-3}{%
\isaconst{sri{\isacharunderscore}{\kern0pt}gd}\ \isavar{slt}\ \isavar{sR}\ \isavar{E}\ \isavar{rk}\ \isavar{ar}\ \isavar{r{\isadigit{0}}{\isachardot}{\kern0pt}{\isadigit{0}}}\ \isavar{{\isasymbeta}}\ {\isacharparenleft}{\kern0pt}\isaconst{insert}\ {\isadigit{0}}\ {\isacharparenleft}{\kern0pt}\isaconst{Suc}\ {\isacharbackquote}{\kern0pt}\ \isavar{N}{\isacharparenright}{\kern0pt}{\isacharparenright}{\kern0pt}\ {\isacharparenleft}{\kern0pt}\isaconst{Suc}\ {\isacharbackquote}{\kern0pt}\ \isavar{M}{\isacharparenright}{\kern0pt}\ \isavar{b}\ {\isasymLongrightarrow}\ \isaconst{sri{\isacharunderscore}{\kern0pt}gd}\ \isavar{slt}\ \isavar{sR}\ \isavar{E}\ \isavar{rk}\ \isavar{ar}\ \isavar{r{\isadigit{0}}{\isachardot}{\kern0pt}{\isadigit{0}}}\ \isavar{{\isasymbeta}}\ \isavar{N}\ \isavar{M}\ {\isacharparenleft}{\kern0pt}\isactrlbold A\ \isactrlbold {\isasymcdot}\ {\isacharparenleft}{\kern0pt}\isactrlbold {\isasymlambda}\isavar{b}{\isacharparenright}{\kern0pt}{\isacharparenright}{\kern0pt}\isasep\isanewline%
}%
\SNIP{Hybrids-Paper-Statements:thm:sri-gd+1-4}{%
\isaconst{sri{\isacharunderscore}{\kern0pt}gd}\ \isavar{slt}\ \isavar{sR}\ \isavar{E}\ \isavar{rk}\ \isavar{ar}\ \isavar{r{\isadigit{0}}{\isachardot}{\kern0pt}{\isadigit{0}}}\ \isavar{{\isasymbeta}}\ {\isacharparenleft}{\kern0pt}\isaconst{insert}\ {\isadigit{0}}\ {\isacharparenleft}{\kern0pt}\isaconst{Suc}\ {\isacharbackquote}{\kern0pt}\ \isavar{N}{\isacharparenright}{\kern0pt}{\isacharparenright}{\kern0pt}\ {\isacharparenleft}{\kern0pt}\isaconst{Suc}\ {\isacharbackquote}{\kern0pt}\ \isavar{M}{\isacharparenright}{\kern0pt}\ \isavar{b}\ {\isasymLongrightarrow}\ \isaconst{sri{\isacharunderscore}{\kern0pt}gd}\ \isavar{slt}\ \isavar{sR}\ \isavar{E}\ \isavar{rk}\ \isavar{ar}\ \isavar{r{\isadigit{0}}{\isachardot}{\kern0pt}{\isadigit{0}}}\ \isavar{{\isasymbeta}}\ \isavar{N}\ \isavar{M}\ {\isacharparenleft}{\kern0pt}{\isacharparenleft}{\kern0pt}\isactrlbold {\isasymlambda}\isavar{b}{\isacharparenright}{\kern0pt}\ \isactrlbold {\isasymcdot}\ {\isacharparenleft}{\kern0pt}\isactrlbold n\isavar{n}{\isacharparenright}{\kern0pt}{\isacharparenright}{\kern0pt}\isasep\isanewline%
}%
\SNIP{Hybrids-Paper-Statements:thm:sri-gd+1-5}{%
{\isasymlbrakk}\isavar{j}\ {\isasymin}\ \isavar{E}{\isacharsemicolon}{\kern0pt}\ \isavar{rk}\ \isavar{j}\ {\isacharequal}{\kern0pt}\ \isavar{r{\isadigit{0}}{\isachardot}{\kern0pt}{\isadigit{0}}}{\isacharsemicolon}{\kern0pt}\ {\isadigit{0}}\ {\isacharless}{\kern0pt}\ \isavar{ar}\ \isavar{j}{\isacharsemicolon}{\kern0pt}\ \isaconst{sri{\isacharunderscore}{\kern0pt}low}\ {\isacharparenleft}{\kern0pt}\isavar{slt}\ \isavar{r{\isadigit{0}}{\isachardot}{\kern0pt}{\isadigit{0}}}{\isacharparenright}{\kern0pt}\ \isavar{{\isasymbeta}}\ \isavar{M}\ \isavar{a}{\isasymrbrakk}\ {\isasymLongrightarrow}\ \isaconst{sri{\isacharunderscore}{\kern0pt}gd}\ \isavar{slt}\ \isavar{sR}\ \isavar{E}\ \isavar{rk}\ \isavar{ar}\ \isavar{r{\isadigit{0}}{\isachardot}{\kern0pt}{\isadigit{0}}}\ \isavar{{\isasymbeta}}\ \isavar{N}\ \isavar{M}\ {\isacharparenleft}{\kern0pt}\isaconst{trmOpr}\ \isavar{j}\ {\isadigit{0}}\ {\isacharbrackleft}{\kern0pt}{\isacharbrackright}{\kern0pt}\ \isactrlbold {\isasymcdot}\ \isavar{a}{\isacharparenright}{\kern0pt}\isasep\isanewline%
}%
\SNIP{Hybrids-Paper-Statements:thm:sri-gd+1-6}{%
{\isasymlbrakk}\isavar{x}\ {\isasymin}\ \isavar{N}{\isacharsemicolon}{\kern0pt}\ \isaconst{sri{\isacharunderscore}{\kern0pt}gd}\ \isavar{slt}\ \isavar{sR}\ \isavar{E}\ \isavar{rk}\ \isavar{ar}\ \isavar{r{\isadigit{0}}{\isachardot}{\kern0pt}{\isadigit{0}}}\ \isavar{{\isasymbeta}}\ \isavar{N}\ {\isacharparenleft}{\kern0pt}\isaconst{insert}\ \isavar{x}\ \isavar{M}{\isacharparenright}{\kern0pt}\ \isavar{t}{\isasymrbrakk}\ {\isasymLongrightarrow}\ \isaconst{sri{\isacharunderscore}{\kern0pt}gd}\ \isavar{slt}\ \isavar{sR}\ \isavar{E}\ \isavar{rk}\ \isavar{ar}\ \isavar{r{\isadigit{0}}{\isachardot}{\kern0pt}{\isadigit{0}}}\ \isavar{{\isasymbeta}}\ \isavar{N}\ \isavar{M}\ {\isacharparenleft}{\kern0pt}\isactrlbold {\isasymnot}\isavar{sR}\ \isavar{r{\isadigit{0}}{\isachardot}{\kern0pt}{\isadigit{0}}}\ \isactrlbold {\isasymcdot}\ \isaconst{trmVar}\ \isavar{x}\ \isactrlbold {\isasymcdot}\ {\isacharparenleft}{\kern0pt}\isactrlbold n\isavar{{\isasymbeta}}{\isacharparenright}{\kern0pt}\ \isactrlbold {\isasymor}\ \isavar{t}{\isacharparenright}{\kern0pt}\isasep\isanewline%
}%
\SNIP{Hybrids-Paper-Statements:thm:sri-gd+1-7}{%
{\isasymnot}\ \isavar{slt}\ \isavar{r{\isadigit{0}}{\isachardot}{\kern0pt}{\isadigit{0}}}\ \isavar{n}\ \isavar{{\isasymbeta}}\ {\isasymor}\ \isaconst{sri{\isacharunderscore}{\kern0pt}gd}\ \isavar{slt}\ \isavar{sR}\ \isavar{E}\ \isavar{rk}\ \isavar{ar}\ \isavar{r{\isadigit{0}}{\isachardot}{\kern0pt}{\isadigit{0}}}\ \isavar{{\isasymbeta}}\ \isavar{N}\ \isavar{M}\ \isavar{t}\ {\isasymLongrightarrow}\ \isaconst{sri{\isacharunderscore}{\kern0pt}gd}\ \isavar{slt}\ \isavar{sR}\ \isavar{E}\ \isavar{rk}\ \isavar{ar}\ \isavar{r{\isadigit{0}}{\isachardot}{\kern0pt}{\isadigit{0}}}\ \isavar{{\isasymbeta}}\ \isavar{N}\ \isavar{M}\ {\isacharparenleft}{\kern0pt}\isactrlbold {\isasymnot}\isavar{sR}\ \isavar{r{\isadigit{0}}{\isachardot}{\kern0pt}{\isadigit{0}}}\ \isactrlbold {\isasymcdot}\ {\isacharparenleft}{\kern0pt}\isactrlbold n\isavar{n}{\isacharparenright}{\kern0pt}\ \isactrlbold {\isasymcdot}\ {\isacharparenleft}{\kern0pt}\isactrlbold n\isavar{{\isasymbeta}}{\isacharparenright}{\kern0pt}\ \isactrlbold {\isasymor}\ \isavar{t}{\isacharparenright}{\kern0pt}\isasep\isanewline%
}%
\SNIP{Hybrids-Paper-Statements:thm:sri-gd+1-8}{%
{\isasymlbrakk}\isavar{x}\ {\isasymin}\ \isavar{N}{\isacharsemicolon}{\kern0pt}\ \isaconst{sri{\isacharunderscore}{\kern0pt}low}\ {\isacharparenleft}{\kern0pt}\isavar{slt}\ \isavar{r{\isadigit{0}}{\isachardot}{\kern0pt}{\isadigit{0}}}{\isacharparenright}{\kern0pt}\ \isavar{{\isasymbeta}}\ \isavar{M}\ \isavar{a}{\isacharsemicolon}{\kern0pt}\ \isaconst{sri{\isacharunderscore}{\kern0pt}gd}\ \isavar{slt}\ \isavar{sR}\ \isavar{E}\ \isavar{rk}\ \isavar{ar}\ \isavar{r{\isadigit{0}}{\isachardot}{\kern0pt}{\isadigit{0}}}\ \isavar{{\isasymbeta}}\ \isavar{N}\ {\isacharparenleft}{\kern0pt}\isaconst{insert}\ \isavar{x}\ \isavar{M}{\isacharparenright}{\kern0pt}\ \isavar{t}{\isasymrbrakk}\ {\isasymLongrightarrow}\ \isaconst{sri{\isacharunderscore}{\kern0pt}gd}\ \isavar{slt}\ \isavar{sR}\ \isavar{E}\ \isavar{rk}\ \isavar{ar}\ \isavar{r{\isadigit{0}}{\isachardot}{\kern0pt}{\isadigit{0}}}\ \isavar{{\isasymbeta}}\ \isavar{N}\ \isavar{M}\ {\isacharparenleft}{\kern0pt}\isactrlbold {\isasymnot}\isaconst{trmVar}\ \isavar{x}\ \isactrlbold {\isacharequal}{\kern0pt}\ \isavar{a}\ \isactrlbold {\isasymor}\ \isavar{t}{\isacharparenright}{\kern0pt}\isasep\isanewline%
}%
\SNIP{Hybrids-Paper-Statements:thm:sri-gd+1-9}{%
{\isasymlbrakk}\isavar{y}\ {\isasymin}\ \isavar{M}{\isacharsemicolon}{\kern0pt}\ {\isasymnot}\ \isavar{slt}\ \isavar{r{\isadigit{0}}{\isachardot}{\kern0pt}{\isadigit{0}}}\ \isavar{m}\ \isavar{{\isasymbeta}}\ {\isasymor}\ \isaconst{sri{\isacharunderscore}{\kern0pt}gd}\ \isavar{slt}\ \isavar{sR}\ \isavar{E}\ \isavar{rk}\ \isavar{ar}\ \isavar{r{\isadigit{0}}{\isachardot}{\kern0pt}{\isadigit{0}}}\ \isavar{{\isasymbeta}}\ \isavar{N}\ \isavar{M}\ \isavar{t}{\isasymrbrakk}\ {\isasymLongrightarrow}\ \isaconst{sri{\isacharunderscore}{\kern0pt}gd}\ \isavar{slt}\ \isavar{sR}\ \isavar{E}\ \isavar{rk}\ \isavar{ar}\ \isavar{r{\isadigit{0}}{\isachardot}{\kern0pt}{\isadigit{0}}}\ \isavar{{\isasymbeta}}\ \isavar{N}\ \isavar{M}\ {\isacharparenleft}{\kern0pt}\isactrlbold {\isasymnot}\isactrlbold n\isavar{m}\ \isactrlbold {\isacharequal}{\kern0pt}\ \isaconst{trmVar}\ \isavar{y}\ \isactrlbold {\isasymor}\ \isavar{t}{\isacharparenright}{\kern0pt}\isasep\isanewline%
}%
\SNIP{Hybrids-Paper-Statements:thm:sri-gd+1-10}{%
\isavar{m}\ {\isasymnoteq}\ \isavar{n}\ {\isasymor}\ \isaconst{sri{\isacharunderscore}{\kern0pt}gd}\ \isavar{slt}\ \isavar{sR}\ \isavar{E}\ \isavar{rk}\ \isavar{ar}\ \isavar{r{\isadigit{0}}{\isachardot}{\kern0pt}{\isadigit{0}}}\ \isavar{{\isasymbeta}}\ \isavar{N}\ \isavar{M}\ \isavar{t}\ {\isasymLongrightarrow}\ \isaconst{sri{\isacharunderscore}{\kern0pt}gd}\ \isavar{slt}\ \isavar{sR}\ \isavar{E}\ \isavar{rk}\ \isavar{ar}\ \isavar{r{\isadigit{0}}{\isachardot}{\kern0pt}{\isadigit{0}}}\ \isavar{{\isasymbeta}}\ \isavar{N}\ \isavar{M}\ {\isacharparenleft}{\kern0pt}\isactrlbold {\isasymnot}\isactrlbold n\isavar{m}\ \isactrlbold {\isacharequal}{\kern0pt}\ \isactrlbold n\isavar{n}\ \isactrlbold {\isasymor}\ \isavar{t}{\isacharparenright}{\kern0pt}}%
}%
\SNIP{Hybrids-Paper-Statements:thm:sri-tab-scanI+1-0}{%
\isakeywordONE{thm}\isamarkupfalse%
\ sri{\isacharunderscore}{\kern0pt}tab{\isacharunderscore}{\kern0pt}scanI%
\isanewline%
}%
\SNIP{Hybrids-Paper-Statements:thm:sri-tab-scanI+1-1}{%
\isa{{\isasymlbrakk}\isaconst{sri{\isacharunderscore}{\kern0pt}ord}\ \isavar{sR}{\isacharsemicolon}{\kern0pt}\ {\isasymAnd}\isabound{k}{\isachardot}{\kern0pt}\ \isabound{k}\ {\isasymin}\ \isavar{E}\ {\isasymLongrightarrow}\ {\isadigit{1}}{\isadigit{0}}\ {\isasymle}\ \isabound{k}{\isacharsemicolon}{\kern0pt}\ {\isasymAnd}\isabound{k}\ \isabound{ts}\ \isabound{{\isasymsigma}}{\isachardot}{\kern0pt}\ {\isasymlbrakk}\isabound{k}\ {\isasymin}\ \isavar{E}{\isacharsemicolon}{\kern0pt}\ \isaconst{length}\ \isabound{ts}\ {\isacharequal}{\kern0pt}\ \isavar{ar}\ \isabound{k}{\isasymrbrakk}\ {\isasymLongrightarrow}\ \isabound{{\isasymsigma}}\ {\isasymdownharpoonleft}\ \isavar{ante}\ \isabound{k}\ \isabound{ts}\ {\isacharequal}{\kern0pt}\ \isavar{ante}\ \isabound{k}\ {\isacharparenleft}{\kern0pt}\isaconst{map}\ {\isacharparenleft}{\kern0pt}{\isacharparenleft}{\kern0pt}{\isasymdownharpoonleft}{\isacharparenright}{\kern0pt}\ \isabound{{\isasymsigma}}{\isacharparenright}{\kern0pt}\ \isabound{ts}{\isacharparenright}{\kern0pt}{\isacharsemicolon}{\kern0pt}\ {\isasymAnd}\isabound{k}\ \isabound{ts}{\isachardot}{\kern0pt}\ {\isasymlbrakk}\isabound{k}\ {\isasymin}\ \isavar{E}{\isacharsemicolon}{\kern0pt}\ \isaconst{length}\ \isabound{ts}\ {\isacharequal}{\kern0pt}\ \isavar{ar}\ \isabound{k}{\isacharsemicolon}{\kern0pt}\ {\isasymforall}\isabound{t}{\isasymin}\isaconst{set}\ \isabound{ts}{\isachardot}{\kern0pt}\ \isaconst{wftx}\ \isavar{E}\ \isabound{t}{\isasymrbrakk}\ {\isasymLongrightarrow}\ \isaconst{wftx}\ \isavar{E}\ {\isacharparenleft}{\kern0pt}\isavar{ante}\ \isabound{k}\ \isabound{ts}{\isacharparenright}{\kern0pt}{\isacharsemicolon}{\kern0pt}\ {\isasymAnd}\isabound{k}\ \isabound{ts}{\isachardot}{\kern0pt}\ {\isasymlbrakk}\isabound{k}\ {\isasymin}\ \isavar{E}{\isacharsemicolon}{\kern0pt}\ \isaconst{length}\ \isabound{ts}\ {\isacharequal}{\kern0pt}\ \isavar{ar}\ \isabound{k}{\isacharsemicolon}{\kern0pt}\ {\isasymforall}\isabound{t}{\isasymin}\isaconst{set}\ \isabound{ts}{\isachardot}{\kern0pt}\ \isaconst{sri{\isacharunderscore}{\kern0pt}ok}\ \isavar{E}\ {\isacharparenleft}{\kern0pt}{\isasymlambda}\isabound{j}{\isachardot}{\kern0pt}\ \isavar{lv}\ \isabound{j}\ {\isacharless}{\kern0pt}\ \isavar{lv}\ \isabound{k}{\isacharparenright}{\kern0pt}\ \isabound{t}{\isasymrbrakk}\ {\isasymLongrightarrow}\ \isaconst{sri{\isacharunderscore}{\kern0pt}ok}\ \isavar{E}\ {\isacharparenleft}{\kern0pt}{\isasymlambda}\isabound{j}{\isachardot}{\kern0pt}\ \isavar{lv}\ \isabound{j}\ {\isacharless}{\kern0pt}\ \isavar{lv}\ \isabound{k}{\isacharparenright}{\kern0pt}\ {\isacharparenleft}{\kern0pt}\isavar{ante}\ \isabound{k}\ \isabound{ts}{\isacharparenright}{\kern0pt}{\isasymrbrakk}\ {\isasymLongrightarrow}\ \isaconst{sri{\isacharunderscore}{\kern0pt}tab}\ \isavar{slt}\ \isavar{sR}\ \isavar{E}\ \isavar{ar}\ \isavar{lv}\ \isavar{ante}}%
}%
\SNIP{Hybrids-Paper-Statements:thm:sri-tab-lvI+1-0}{%
\isakeywordONE{thm}\isamarkupfalse%
\ sri{\isacharunderscore}{\kern0pt}tab{\isacharunderscore}{\kern0pt}lvI%
\isanewline%
}%
\SNIP{Hybrids-Paper-Statements:thm:sri-tab-lvI+1-1}{%
\isa{{\isasymlbrakk}\isaconst{sri{\isacharunderscore}{\kern0pt}ord}\ \isavar{sR}{\isacharsemicolon}{\kern0pt}\ {\isasymAnd}\isabound{k}{\isachardot}{\kern0pt}\ \isabound{k}\ {\isasymin}\ \isavar{E}\ {\isasymLongrightarrow}\ {\isadigit{1}}{\isadigit{0}}\ {\isasymle}\ \isabound{k}{\isacharsemicolon}{\kern0pt}\ {\isasymAnd}\isabound{k}\ \isabound{ts}\ \isabound{{\isasymsigma}}{\isachardot}{\kern0pt}\ {\isasymlbrakk}\isabound{k}\ {\isasymin}\ \isavar{E}{\isacharsemicolon}{\kern0pt}\ \isaconst{length}\ \isabound{ts}\ {\isacharequal}{\kern0pt}\ \isavar{ar}\ \isabound{k}{\isasymrbrakk}\ {\isasymLongrightarrow}\ \isabound{{\isasymsigma}}\ {\isasymdownharpoonleft}\ \isavar{ante}\ \isabound{k}\ \isabound{ts}\ {\isacharequal}{\kern0pt}\ \isavar{ante}\ \isabound{k}\ {\isacharparenleft}{\kern0pt}\isaconst{map}\ {\isacharparenleft}{\kern0pt}{\isacharparenleft}{\kern0pt}{\isasymdownharpoonleft}{\isacharparenright}{\kern0pt}\ \isabound{{\isasymsigma}}{\isacharparenright}{\kern0pt}\ \isabound{ts}{\isacharparenright}{\kern0pt}{\isacharsemicolon}{\kern0pt}\ {\isasymAnd}\isabound{k}\ \isabound{ts}{\isachardot}{\kern0pt}\ {\isasymlbrakk}\isabound{k}\ {\isasymin}\ \isavar{E}{\isacharsemicolon}{\kern0pt}\ \isaconst{length}\ \isabound{ts}\ {\isacharequal}{\kern0pt}\ \isavar{ar}\ \isabound{k}{\isacharsemicolon}{\kern0pt}\ {\isasymforall}\isabound{t}{\isasymin}\isaconst{set}\ \isabound{ts}{\isachardot}{\kern0pt}\ \isaconst{wftx}\ \isavar{E}\ \isabound{t}{\isasymrbrakk}\ {\isasymLongrightarrow}\ \isaconst{wftx}\ \isavar{E}\ {\isacharparenleft}{\kern0pt}\isavar{ante}\ \isabound{k}\ \isabound{ts}{\isacharparenright}{\kern0pt}{\isacharsemicolon}{\kern0pt}\ {\isasymAnd}\isabound{k}\ \isabound{ts}{\isachardot}{\kern0pt}\ {\isasymlbrakk}\isabound{k}\ {\isasymin}\ \isavar{E}{\isacharsemicolon}{\kern0pt}\ \isaconst{length}\ \isabound{ts}\ {\isacharequal}{\kern0pt}\ \isavar{ar}\ \isabound{k}{\isacharsemicolon}{\kern0pt}\ {\isasymforall}\isabound{t}{\isasymin}\isaconst{set}\ \isabound{ts}{\isachardot}{\kern0pt}\ \isaconst{sri{\isacharunderscore}{\kern0pt}ok}\ \isavar{E}\ {\isacharparenleft}{\kern0pt}{\isasymlambda}\isabound{j}{\isachardot}{\kern0pt}\ \isavar{lv}\ \isabound{j}\ {\isacharless}{\kern0pt}\ \isavar{lv}\ \isabound{k}{\isacharparenright}{\kern0pt}\ \isabound{t}{\isasymrbrakk}\ {\isasymLongrightarrow}\ \isaconst{sri{\isacharunderscore}{\kern0pt}ok}\ \isavar{E}\ {\isacharparenleft}{\kern0pt}{\isasymlambda}\isabound{j}{\isachardot}{\kern0pt}\ \isavar{lv}\ \isabound{j}\ {\isacharless}{\kern0pt}\ \isavar{lv}\ \isabound{k}{\isacharparenright}{\kern0pt}\ {\isacharparenleft}{\kern0pt}\isavar{ante}\ \isabound{k}\ \isabound{ts}{\isacharparenright}{\kern0pt}{\isasymrbrakk}\ {\isasymLongrightarrow}\ \isaconst{sri{\isacharunderscore}{\kern0pt}tab{\isacharunderscore}{\kern0pt}lv}\ \isavar{slt}\ \isavar{sR}\ \isavar{E}\ \isavar{ar}\ \isavar{lv}\ \isavar{ante}}%
}%
\SNIP{Hybrids-Paper-Statements:thm:grk-tab-lv+1-0}{%
\isakeywordONE{thm}\isamarkupfalse%
\ grk{\isacharunderscore}{\kern0pt}tab{\isacharunderscore}{\kern0pt}lv%
\isanewline%
}%
\SNIP{Hybrids-Paper-Statements:thm:grk-tab-lv+1-1}{%
\isa{\isaconst{sri{\isacharunderscore}{\kern0pt}ord}\ \isavar{sR}\ {\isasymLongrightarrow}\ \isaconst{sri{\isacharunderscore}{\kern0pt}tab{\isacharunderscore}{\kern0pt}lv}\ \isavar{slt}\ \isavar{sR}\ \isaconst{grk{\isacharunderscore}{\kern0pt}E}\ \isaconst{grk{\isacharunderscore}{\kern0pt}ar}\ \isaconst{grk{\isacharunderscore}{\kern0pt}lv}\ \isaconst{grk{\isacharunderscore}{\kern0pt}ante}}%
}%
\SNIP{Hybrids-Paper-Statements:thm:rku-tab-lv+1-0}{%
\isakeywordONE{thm}\isamarkupfalse%
\ rku{\isacharunderscore}{\kern0pt}tab{\isacharunderscore}{\kern0pt}lv%
\isanewline%
}%
\SNIP{Hybrids-Paper-Statements:thm:rku-tab-lv+1-1}{%
\isa{\isaconst{sri{\isacharunderscore}{\kern0pt}ord}\ \isavar{sR}\ {\isasymLongrightarrow}\ \isaconst{sri{\isacharunderscore}{\kern0pt}tab{\isacharunderscore}{\kern0pt}lv}\ \isavar{slt}\ \isavar{sR}\ \isaconst{rku{\isacharunderscore}{\kern0pt}E}\ \isaconst{rku{\isacharunderscore}{\kern0pt}ar}\ \isaconst{rku{\isacharunderscore}{\kern0pt}lv}\ \isaconst{rku{\isacharunderscore}{\kern0pt}ante}}%
}%
\SNIP{Hybrids-Paper-Statements:thm:sri-bad-not-gd+1-0}{%
\isakeywordONE{thm}\isamarkupfalse%
\ sri{\isacharunderscore}{\kern0pt}bad{\isacharunderscore}{\kern0pt}not{\isacharunderscore}{\kern0pt}gd%
\isanewline%
}%
\SNIP{Hybrids-Paper-Statements:thm:sri-bad-not-gd+1-1}{%
\isa{{\isasymnot}\ \isavar{slt}\ {\isacharparenleft}{\kern0pt}\isavar{rk}\ {\isadigit{1}}{\isadigit{0}}{\isacharparenright}{\kern0pt}\ \isavar{n}\ \isavar{n}\ {\isasymLongrightarrow}\ {\isasymnot}\ \isaconst{sri{\isacharunderscore}{\kern0pt}gd}\ \isavar{slt}\ \isavar{sR}\ {\isacharbraceleft}{\kern0pt}{\isadigit{1}}{\isadigit{0}}{\isacharbraceright}{\kern0pt}\ \isavar{rk}\ {\isacharparenleft}{\kern0pt}{\isasymlambda}{\isacharunderscore}{\kern0pt}{\isachardot}{\kern0pt}\ {\isadigit{1}}{\isacharparenright}{\kern0pt}\ {\isacharparenleft}{\kern0pt}\isavar{rk}\ {\isadigit{1}}{\isadigit{0}}{\isacharparenright}{\kern0pt}\ \isavar{n}\ {\isacharbraceleft}{\kern0pt}{\isacharbraceright}{\kern0pt}\ {\isacharbraceleft}{\kern0pt}{\isacharbraceright}{\kern0pt}\ {\isacharparenleft}{\kern0pt}\isaconst{sri{\isacharunderscore}{\kern0pt}bad{\isacharunderscore}{\kern0pt}ante}\ {\isadigit{1}}{\isadigit{0}}\ {\isacharbrackleft}{\kern0pt}\isactrlbold n\isavar{n}{\isacharbrackright}{\kern0pt}{\isacharparenright}{\kern0pt}}%
}%
\SNIP{Hybrids-Paper-Statements:thm:sri-accPhi-def+1-0}{%
\isakeywordONE{thm}\isamarkupfalse%
\ sri{\isacharunderscore}{\kern0pt}accPhi{\isacharunderscore}{\kern0pt}def%
\isanewline%
}%
\SNIP{Hybrids-Paper-Statements:thm:sri-accPhi-def+1-1}{%
\isa{\isaconst{sri{\isacharunderscore}{\kern0pt}accPhi}\ \isavar{sR}\ {\isasymequiv}\ \isactrlbold A\ \isactrlbold {\isasymcdot}\ {\isacharparenleft}{\kern0pt}\isactrlbold {\isasymlambda}{\isacharparenleft}{\kern0pt}\isactrlbold {\isasymnot}\isaconst{lift}\ {\isadigit{0}}\ {\isadigit{3}}\ \isavar{sR}\ \isactrlbold {\isasymcdot}\ \isactrlbold v\isactrlsub {\isadigit{0}}\ \isactrlbold {\isasymcdot}\ \isaconst{trmVar}\ {\isadigit{1}}\ \isactrlbold {\isasymor}\ \isaconst{trmVar}\ {\isadigit{2}}\ \isactrlbold {\isasymcdot}\ \isactrlbold v\isactrlsub {\isadigit{0}}{\isacharparenright}{\kern0pt}{\isacharparenright}{\kern0pt}}%
}%
\SNIP{Hybrids-Paper-Statements:thm:sri-acc-def+1-0}{%
\isakeywordONE{thm}\isamarkupfalse%
\ sri{\isacharunderscore}{\kern0pt}acc{\isacharunderscore}{\kern0pt}def%
\isanewline%
}%
\SNIP{Hybrids-Paper-Statements:thm:sri-acc-def+1-1}{%
\isa{\isaconst{sri{\isacharunderscore}{\kern0pt}acc}\ \isavar{sR}\ {\isasymequiv}\ \isaconst{trmFix}\ {\isacharparenleft}{\kern0pt}\isactrlbold {\isasymlambda}{\isacharparenleft}{\kern0pt}\isactrlbold {\isasymlambda}\isaconst{sri{\isacharunderscore}{\kern0pt}accPhi}\ \isavar{sR}{\isacharparenright}{\kern0pt}{\isacharparenright}{\kern0pt}}%
}%
\SNIP{Hybrids-Paper-Statements:thm:sri-ltR-def+1-0}{%
\isakeywordONE{thm}\isamarkupfalse%
\ sri{\isacharunderscore}{\kern0pt}ltR{\isacharunderscore}{\kern0pt}def%
\isanewline%
}%
\SNIP{Hybrids-Paper-Statements:thm:sri-ltR-def+1-1}{%
\isa{\isaconst{sri{\isacharunderscore}{\kern0pt}ltR}\ {\isasymequiv}\ \isactrlbold {\isasymlambda}{\isacharparenleft}{\kern0pt}\isactrlbold {\isasymlambda}\isaconst{sri{\isacharunderscore}{\kern0pt}ltT}\ {\isacharparenleft}{\kern0pt}\isaconst{trmVar}\ {\isadigit{1}}{\isacharparenright}{\kern0pt}\ \isactrlbold v\isactrlsub {\isadigit{0}}{\isacharparenright}{\kern0pt}}%
}%
\SNIP{Hybrids-Paper-Statements:thm:sri-ltR-wosr+1-0}{%
\isakeywordONE{thm}\isamarkupfalse%
\ sri{\isacharunderscore}{\kern0pt}ltR{\isacharunderscore}{\kern0pt}wosr%
\isanewline%
}%
\SNIP{Hybrids-Paper-Statements:thm:sri-ltR-wosr+1-1}{%
\isa{{\isasymexists}\isabound{s}{\isachardot}{\kern0pt}\ \isaconst{wosr}\ \isabound{s}\ {\isacharparenleft}{\kern0pt}\isaconst{sri{\isacharunderscore}{\kern0pt}ltR}\ \isactrlbold {\isasymcdot}\ {\isacharparenleft}{\kern0pt}\isactrlbold n\isavar{a}{\isacharparenright}{\kern0pt}\ \isactrlbold {\isasymcdot}\ {\isacharparenleft}{\kern0pt}\isactrlbold n\isavar{b}{\isacharparenright}{\kern0pt}{\isacharparenright}{\kern0pt}\ {\isasymlbrace}\isavar{a}\ {\isacharless}{\kern0pt}\ \isavar{b}{\isasymrbrace}}%
}%
\SNIP{Hybrids-Paper-Statements:thm:sri-ord-num+1-0}{%
\isakeywordONE{thm}\isamarkupfalse%
\ sri{\isacharunderscore}{\kern0pt}ord{\isacharunderscore}{\kern0pt}num%
\isanewline%
}%
\SNIP{Hybrids-Paper-Statements:thm:sri-ord-num+1-1}{%
\isa{\isaconst{sri{\isacharunderscore}{\kern0pt}ord}\ \isaconst{sri{\isacharunderscore}{\kern0pt}nR}}%
}%
\SNIP{Hybrids-Paper-Statements:thm:sri-tab-numI+1-0}{%
\isakeywordONE{thm}\isamarkupfalse%
\ sri{\isacharunderscore}{\kern0pt}tab{\isacharunderscore}{\kern0pt}numI%
\isanewline%
}%
\SNIP{Hybrids-Paper-Statements:thm:sri-tab-numI+1-1}{%
\isa{{\isasymlbrakk}{\isasymAnd}\isabound{k}{\isachardot}{\kern0pt}\ \isabound{k}\ {\isasymin}\ \isavar{E}\ {\isasymLongrightarrow}\ {\isadigit{1}}{\isadigit{0}}\ {\isasymle}\ \isabound{k}{\isacharsemicolon}{\kern0pt}\ {\isasymAnd}\isabound{k}\ \isabound{ts}\ \isabound{{\isasymsigma}}{\isachardot}{\kern0pt}\ {\isasymlbrakk}\isabound{k}\ {\isasymin}\ \isavar{E}{\isacharsemicolon}{\kern0pt}\ \isaconst{length}\ \isabound{ts}\ {\isacharequal}{\kern0pt}\ \isavar{ar}\ \isabound{k}{\isasymrbrakk}\ {\isasymLongrightarrow}\ \isabound{{\isasymsigma}}\ {\isasymdownharpoonleft}\ \isavar{ante}\ \isabound{k}\ \isabound{ts}\ {\isacharequal}{\kern0pt}\ \isavar{ante}\ \isabound{k}\ {\isacharparenleft}{\kern0pt}\isaconst{map}\ {\isacharparenleft}{\kern0pt}{\isacharparenleft}{\kern0pt}{\isasymdownharpoonleft}{\isacharparenright}{\kern0pt}\ \isabound{{\isasymsigma}}{\isacharparenright}{\kern0pt}\ \isabound{ts}{\isacharparenright}{\kern0pt}{\isacharsemicolon}{\kern0pt}\ {\isasymAnd}\isabound{k}\ \isabound{ts}{\isachardot}{\kern0pt}\ {\isasymlbrakk}\isabound{k}\ {\isasymin}\ \isavar{E}{\isacharsemicolon}{\kern0pt}\ \isaconst{length}\ \isabound{ts}\ {\isacharequal}{\kern0pt}\ \isavar{ar}\ \isabound{k}{\isacharsemicolon}{\kern0pt}\ {\isasymforall}\isabound{t}{\isasymin}\isaconst{set}\ \isabound{ts}{\isachardot}{\kern0pt}\ \isaconst{wftx}\ \isavar{E}\ \isabound{t}{\isasymrbrakk}\ {\isasymLongrightarrow}\ \isaconst{wftx}\ \isavar{E}\ {\isacharparenleft}{\kern0pt}\isavar{ante}\ \isabound{k}\ \isabound{ts}{\isacharparenright}{\kern0pt}{\isacharsemicolon}{\kern0pt}\ {\isasymAnd}\isabound{k}\ \isabound{ns}{\isachardot}{\kern0pt}\ {\isasymlbrakk}\isabound{k}\ {\isasymin}\ \isavar{E}{\isacharsemicolon}{\kern0pt}\ \isaconst{length}\ \isabound{ns}\ {\isacharequal}{\kern0pt}\ \isavar{ar}\ \isabound{k}{\isasymrbrakk}\ {\isasymLongrightarrow}\ \isaconst{sri{\isacharunderscore}{\kern0pt}gd}\ \isaconst{sri{\isacharunderscore}{\kern0pt}nlt}\ \isaconst{sri{\isacharunderscore}{\kern0pt}nR}\ \isavar{E}\ \isavar{lv}\ \isavar{ar}\ {\isacharparenleft}{\kern0pt}\isavar{lv}\ \isabound{k}{\isacharparenright}{\kern0pt}\ {\isacharparenleft}{\kern0pt}if\ {\isadigit{0}}\ {\isacharless}{\kern0pt}\ \isavar{ar}\ \isabound{k}\ then\ \isaconst{hd}\ \isabound{ns}\ else\ {\isadigit{0}}{\isacharparenright}{\kern0pt}\ {\isacharbraceleft}{\kern0pt}{\isacharbraceright}{\kern0pt}\ {\isacharbraceleft}{\kern0pt}{\isacharbraceright}{\kern0pt}\ {\isacharparenleft}{\kern0pt}\isavar{ante}\ \isabound{k}\ {\isacharparenleft}{\kern0pt}\isaconst{map}\ \isaconst{trm{\isacharunderscore}{\kern0pt}num}\ \isabound{ns}{\isacharparenright}{\kern0pt}{\isacharparenright}{\kern0pt}{\isasymrbrakk}\ {\isasymLongrightarrow}\ \isaconst{sri{\isacharunderscore}{\kern0pt}tab}\ \isaconst{sri{\isacharunderscore}{\kern0pt}nlt}\ \isaconst{sri{\isacharunderscore}{\kern0pt}nR}\ \isavar{E}\ \isavar{ar}\ \isavar{lv}\ \isavar{ante}}%
}%
\SNIP{Hybrids-Paper-Statements:thm:sri-tab-wfI+1-0}{%
\isakeywordONE{thm}\isamarkupfalse%
\ sri{\isacharunderscore}{\kern0pt}tab{\isacharunderscore}{\kern0pt}wfI%
\isanewline%
}%
\SNIP{Hybrids-Paper-Statements:thm:sri-tab-wfI+1-1}{%
\isa{{\isasymlbrakk}\isaconst{sri{\isacharunderscore}{\kern0pt}ord}\ \isavar{sR}{\isacharsemicolon}{\kern0pt}\ {\isasymAnd}\isabound{r}{\isachardot}{\kern0pt}\ \isaconst{wf{\isacharunderscore}{\kern0pt}on}\ \isactrlbold {\isasymnat}\ {\isacharbraceleft}{\kern0pt}{\isacharparenleft}{\kern0pt}\isabound{x}{\isacharcomma}{\kern0pt}\ \isabound{y}{\isacharparenright}{\kern0pt}{\isachardot}{\kern0pt}\ \isavar{slt}\ \isabound{r}\ \isabound{x}\ \isabound{y}{\isacharbraceright}{\kern0pt}{\isacharsemicolon}{\kern0pt}\ {\isasymAnd}\isabound{k}{\isachardot}{\kern0pt}\ \isabound{k}\ {\isasymin}\ \isavar{E}\ {\isasymLongrightarrow}\ {\isadigit{1}}{\isadigit{0}}\ {\isasymle}\ \isabound{k}{\isacharsemicolon}{\kern0pt}\ {\isasymAnd}\isabound{k}\ \isabound{ts}\ \isabound{{\isasymsigma}}{\isachardot}{\kern0pt}\ {\isasymlbrakk}\isabound{k}\ {\isasymin}\ \isavar{E}{\isacharsemicolon}{\kern0pt}\ \isaconst{length}\ \isabound{ts}\ {\isacharequal}{\kern0pt}\ \isavar{ar}\ \isabound{k}{\isasymrbrakk}\ {\isasymLongrightarrow}\ \isabound{{\isasymsigma}}\ {\isasymdownharpoonleft}\ \isavar{ante}\ \isabound{k}\ \isabound{ts}\ {\isacharequal}{\kern0pt}\ \isavar{ante}\ \isabound{k}\ {\isacharparenleft}{\kern0pt}\isaconst{map}\ {\isacharparenleft}{\kern0pt}{\isacharparenleft}{\kern0pt}{\isasymdownharpoonleft}{\isacharparenright}{\kern0pt}\ \isabound{{\isasymsigma}}{\isacharparenright}{\kern0pt}\ \isabound{ts}{\isacharparenright}{\kern0pt}{\isacharsemicolon}{\kern0pt}\ {\isasymAnd}\isabound{k}\ \isabound{ts}{\isachardot}{\kern0pt}\ {\isasymlbrakk}\isabound{k}\ {\isasymin}\ \isavar{E}{\isacharsemicolon}{\kern0pt}\ \isaconst{length}\ \isabound{ts}\ {\isacharequal}{\kern0pt}\ \isavar{ar}\ \isabound{k}{\isacharsemicolon}{\kern0pt}\ {\isasymforall}\isabound{t}{\isasymin}\isaconst{set}\ \isabound{ts}{\isachardot}{\kern0pt}\ \isaconst{wftx}\ \isavar{E}\ \isabound{t}{\isasymrbrakk}\ {\isasymLongrightarrow}\ \isaconst{wftx}\ \isavar{E}\ {\isacharparenleft}{\kern0pt}\isavar{ante}\ \isabound{k}\ \isabound{ts}{\isacharparenright}{\kern0pt}{\isacharsemicolon}{\kern0pt}\ {\isasymAnd}\isabound{k}\ \isabound{ns}{\isachardot}{\kern0pt}\ {\isasymlbrakk}\isabound{k}\ {\isasymin}\ \isavar{E}{\isacharsemicolon}{\kern0pt}\ \isaconst{length}\ \isabound{ns}\ {\isacharequal}{\kern0pt}\ \isavar{ar}\ \isabound{k}{\isasymrbrakk}\ {\isasymLongrightarrow}\ \isaconst{sri{\isacharunderscore}{\kern0pt}gd}\ \isavar{slt}\ \isavar{sR}\ \isavar{E}\ \isavar{lv}\ \isavar{ar}\ {\isacharparenleft}{\kern0pt}\isavar{lv}\ \isabound{k}{\isacharparenright}{\kern0pt}\ {\isacharparenleft}{\kern0pt}if\ {\isadigit{0}}\ {\isacharless}{\kern0pt}\ \isavar{ar}\ \isabound{k}\ then\ \isaconst{hd}\ \isabound{ns}\ else\ {\isadigit{0}}{\isacharparenright}{\kern0pt}\ {\isacharbraceleft}{\kern0pt}{\isacharbraceright}{\kern0pt}\ {\isacharbraceleft}{\kern0pt}{\isacharbraceright}{\kern0pt}\ {\isacharparenleft}{\kern0pt}\isavar{ante}\ \isabound{k}\ {\isacharparenleft}{\kern0pt}\isaconst{map}\ \isaconst{trm{\isacharunderscore}{\kern0pt}num}\ \isabound{ns}{\isacharparenright}{\kern0pt}{\isacharparenright}{\kern0pt}{\isasymrbrakk}\ {\isasymLongrightarrow}\ \isaconst{sri{\isacharunderscore}{\kern0pt}tab}\ \isavar{slt}\ \isavar{sR}\ \isavar{E}\ \isavar{ar}\ \isavar{lv}\ \isavar{ante}}%
}%
\SNIP{Hybrids-Paper-Statements:thm:sri-lex-num+1-0}{%
\isakeywordONE{thm}\isamarkupfalse%
\ sri{\isacharunderscore}{\kern0pt}lex{\isacharunderscore}{\kern0pt}num%
\isanewline%
}%
\SNIP{Hybrids-Paper-Statements:thm:sri-lex-num+1-1}{%
\isa{\isaconst{sri{\isacharunderscore}{\kern0pt}ord{\isachardot}{\kern0pt}sri{\isacharunderscore}{\kern0pt}lex}\ \isaconst{sri{\isacharunderscore}{\kern0pt}nlt}\ {\isacharequal}{\kern0pt}\ \isaconst{less{\isacharunderscore}{\kern0pt}than}\ {\isacharless}{\kern0pt}{\isacharasterisk}{\kern0pt}lex{\isacharasterisk}{\kern0pt}{\isachargreater}{\kern0pt}\ \isaconst{less{\isacharunderscore}{\kern0pt}than}}%
}%
\SNIP{Hybrids-Paper-Statements:thm:sri-ordv-num+1-0}{%
\isakeywordONE{thm}\isamarkupfalse%
\ sri{\isacharunderscore}{\kern0pt}ordv{\isacharunderscore}{\kern0pt}num%
\isanewline%
}%
\SNIP{Hybrids-Paper-Statements:thm:sri-ordv-num+1-1}{%
\isa{\isaconst{sri{\isacharunderscore}{\kern0pt}ordv}\ \isaconst{sri{\isacharunderscore}{\kern0pt}nlt}\ \isaconst{sri{\isacharunderscore}{\kern0pt}nR}}%
}%
\SNIP{Hybrids-Paper-Statements:thm:sri-ord-mix+1-0}{%
\isakeywordONE{thm}\isamarkupfalse%
\ sri{\isacharunderscore}{\kern0pt}ord{\isacharunderscore}{\kern0pt}mix%
\isanewline%
}%
\SNIP{Hybrids-Paper-Statements:thm:sri-ord-mix+1-1}{%
\isa{{\isasymlbrakk}\isaconst{sri{\isacharunderscore}{\kern0pt}ord}\ \isavar{sR{\isadigit{1}}{\isachardot}{\kern0pt}{\isadigit{0}}}{\isacharsemicolon}{\kern0pt}\ \isaconst{sri{\isacharunderscore}{\kern0pt}ord}\ \isavar{sR{\isadigit{2}}{\isachardot}{\kern0pt}{\isadigit{0}}}{\isasymrbrakk}\ {\isasymLongrightarrow}\ \isaconst{sri{\isacharunderscore}{\kern0pt}ord}\ {\isacharparenleft}{\kern0pt}\isaconst{sri{\isacharunderscore}{\kern0pt}mix}\ \isavar{P}\ \isavar{sR{\isadigit{1}}{\isachardot}{\kern0pt}{\isadigit{0}}}\ \isavar{sR{\isadigit{2}}{\isachardot}{\kern0pt}{\isadigit{0}}}{\isacharparenright}{\kern0pt}}%
}%
\SNIP{Hybrids-Paper-Statements:thm:sri-ordv-mix+1-0}{%
\isakeywordONE{thm}\isamarkupfalse%
\ sri{\isacharunderscore}{\kern0pt}ordv{\isacharunderscore}{\kern0pt}mix%
\isanewline%
}%
\SNIP{Hybrids-Paper-Statements:thm:sri-ordv-mix+1-1}{%
\isa{{\isasymlbrakk}\isaconst{sri{\isacharunderscore}{\kern0pt}ordv}\ \isavar{slt{\isadigit{1}}{\isachardot}{\kern0pt}{\isadigit{0}}}\ \isavar{sR{\isadigit{1}}{\isachardot}{\kern0pt}{\isadigit{0}}}{\isacharsemicolon}{\kern0pt}\ \isaconst{sri{\isacharunderscore}{\kern0pt}ordv}\ \isavar{slt{\isadigit{2}}{\isachardot}{\kern0pt}{\isadigit{0}}}\ \isavar{sR{\isadigit{2}}{\isachardot}{\kern0pt}{\isadigit{0}}}{\isasymrbrakk}\ {\isasymLongrightarrow}\ \isaconst{sri{\isacharunderscore}{\kern0pt}ordv}\ {\isacharparenleft}{\kern0pt}\isaconst{sri{\isacharunderscore}{\kern0pt}mix}\ \isavar{P}\ \isavar{slt{\isadigit{1}}{\isachardot}{\kern0pt}{\isadigit{0}}}\ \isavar{slt{\isadigit{2}}{\isachardot}{\kern0pt}{\isadigit{0}}}{\isacharparenright}{\kern0pt}\ {\isacharparenleft}{\kern0pt}\isaconst{sri{\isacharunderscore}{\kern0pt}mix}\ \isavar{P}\ \isavar{sR{\isadigit{1}}{\isachardot}{\kern0pt}{\isadigit{0}}}\ \isavar{sR{\isadigit{2}}{\isachardot}{\kern0pt}{\isadigit{0}}}{\isacharparenright}{\kern0pt}}%
}%
\SNIP{Hybrids-Paper-Statements:thm:sri-gd-pkg-cong+1-0}{%
\isakeywordONE{thm}\isamarkupfalse%
\ sri{\isacharunderscore}{\kern0pt}gd{\isacharunderscore}{\kern0pt}pkg{\isacharunderscore}{\kern0pt}cong%
\isanewline%
}%
\SNIP{Hybrids-Paper-Statements:thm:sri-gd-pkg-cong+1-1}{%
\isa{{\isasymlbrakk}\isaconst{sri{\isacharunderscore}{\kern0pt}gd}\ \isavar{slt}\ \isavar{sR}\ \isavar{E}\ \isavar{rk}\ \isavar{ar}\ \isavar{r{\isadigit{0}}{\isachardot}{\kern0pt}{\isadigit{0}}}\ \isavar{{\isasymbeta}}\ \isavar{N}\ \isavar{M}\ \isavar{t}{\isacharsemicolon}{\kern0pt}\ \isavar{slt{\isacharprime}{\kern0pt}}\ \isavar{r{\isadigit{0}}{\isachardot}{\kern0pt}{\isadigit{0}}}\ {\isacharequal}{\kern0pt}\ \isavar{slt}\ \isavar{r{\isadigit{0}}{\isachardot}{\kern0pt}{\isadigit{0}}}{\isacharsemicolon}{\kern0pt}\ \isavar{sR{\isacharprime}{\kern0pt}}\ \isavar{r{\isadigit{0}}{\isachardot}{\kern0pt}{\isadigit{0}}}\ {\isacharequal}{\kern0pt}\ \isavar{sR}\ \isavar{r{\isadigit{0}}{\isachardot}{\kern0pt}{\isadigit{0}}}{\isasymrbrakk}\ {\isasymLongrightarrow}\ \isaconst{sri{\isacharunderscore}{\kern0pt}gd}\ \isavar{slt{\isacharprime}{\kern0pt}}\ \isavar{sR{\isacharprime}{\kern0pt}}\ \isavar{E}\ \isavar{rk}\ \isavar{ar}\ \isavar{r{\isadigit{0}}{\isachardot}{\kern0pt}{\isadigit{0}}}\ \isavar{{\isasymbeta}}\ \isavar{N}\ \isavar{M}\ \isavar{t}}%
}%
\SNIP{Hybrids-Paper-Statements:thm:sri-tab-pkg-cong+1-0}{%
\isakeywordONE{thm}\isamarkupfalse%
\ sri{\isacharunderscore}{\kern0pt}tab{\isacharunderscore}{\kern0pt}pkg{\isacharunderscore}{\kern0pt}cong%
\isanewline%
}%
\SNIP{Hybrids-Paper-Statements:thm:sri-tab-pkg-cong+1-1}{%
\isa{{\isasymlbrakk}\isaconst{sri{\isacharunderscore}{\kern0pt}tab}\ \isavar{slt}\ \isavar{sR}\ \isavar{E}\ \isavar{ar}\ \isavar{lv}\ \isavar{ante}{\isacharsemicolon}{\kern0pt}\ \isaconst{sri{\isacharunderscore}{\kern0pt}ord}\ \isavar{sR{\isacharprime}{\kern0pt}}{\isacharsemicolon}{\kern0pt}\ {\isasymAnd}\isabound{r}{\isachardot}{\kern0pt}\ \isabound{r}\ {\isasymin}\ \isavar{lv}\ {\isacharbackquote}{\kern0pt}\ \isavar{E}\ {\isasymLongrightarrow}\ \isavar{slt{\isacharprime}{\kern0pt}}\ \isabound{r}\ {\isacharequal}{\kern0pt}\ \isavar{slt}\ \isabound{r}{\isacharsemicolon}{\kern0pt}\ {\isasymAnd}\isabound{r}{\isachardot}{\kern0pt}\ \isabound{r}\ {\isasymin}\ \isavar{lv}\ {\isacharbackquote}{\kern0pt}\ \isavar{E}\ {\isasymLongrightarrow}\ \isavar{sR{\isacharprime}{\kern0pt}}\ \isabound{r}\ {\isacharequal}{\kern0pt}\ \isavar{sR}\ \isabound{r}{\isasymrbrakk}\ {\isasymLongrightarrow}\ \isaconst{sri{\isacharunderscore}{\kern0pt}tab}\ \isavar{slt{\isacharprime}{\kern0pt}}\ \isavar{sR{\isacharprime}{\kern0pt}}\ \isavar{E}\ \isavar{ar}\ \isavar{lv}\ \isavar{ante}}%
}%
\SNIP{Hybrids-Paper-Statements:thm:sri-un-tab-mix+1-0}{%
\isakeywordONE{thm}\isamarkupfalse%
\ sri{\isacharunderscore}{\kern0pt}un{\isacharunderscore}{\kern0pt}tab{\isacharunderscore}{\kern0pt}mix%
\isanewline%
}%
\SNIP{Hybrids-Paper-Statements:thm:sri-un-tab-mix+1-1}{%
\isa{{\isasymlbrakk}\isaconst{sri{\isacharunderscore}{\kern0pt}tab}\ \isavar{slt{\isadigit{1}}{\isachardot}{\kern0pt}{\isadigit{0}}}\ \isavar{sR{\isadigit{1}}{\isachardot}{\kern0pt}{\isadigit{0}}}\ \isavar{E{\isadigit{1}}{\isachardot}{\kern0pt}{\isadigit{0}}}\ \isavar{ar{\isadigit{1}}{\isachardot}{\kern0pt}{\isadigit{0}}}\ \isavar{rk{\isadigit{1}}{\isachardot}{\kern0pt}{\isadigit{0}}}\ \isavar{ante{\isadigit{1}}{\isachardot}{\kern0pt}{\isadigit{0}}}{\isacharsemicolon}{\kern0pt}\ \isaconst{sri{\isacharunderscore}{\kern0pt}tab}\ \isavar{slt{\isadigit{2}}{\isachardot}{\kern0pt}{\isadigit{0}}}\ \isavar{sR{\isadigit{2}}{\isachardot}{\kern0pt}{\isadigit{0}}}\ \isavar{E{\isadigit{2}}{\isachardot}{\kern0pt}{\isadigit{0}}}\ \isavar{ar{\isadigit{2}}{\isachardot}{\kern0pt}{\isadigit{0}}}\ \isavar{rk{\isadigit{2}}{\isachardot}{\kern0pt}{\isadigit{0}}}\ \isavar{ante{\isadigit{2}}{\isachardot}{\kern0pt}{\isadigit{0}}}{\isacharsemicolon}{\kern0pt}\ \isavar{E{\isadigit{1}}{\isachardot}{\kern0pt}{\isadigit{0}}}\ {\isasyminter}\ \isavar{E{\isadigit{2}}{\isachardot}{\kern0pt}{\isadigit{0}}}\ {\isacharequal}{\kern0pt}\ {\isacharbraceleft}{\kern0pt}{\isacharbraceright}{\kern0pt}{\isacharsemicolon}{\kern0pt}\ \isavar{rk{\isadigit{1}}{\isachardot}{\kern0pt}{\isadigit{0}}}\ {\isacharbackquote}{\kern0pt}\ \isavar{E{\isadigit{1}}{\isachardot}{\kern0pt}{\isadigit{0}}}\ {\isasyminter}\ \isavar{rk{\isadigit{2}}{\isachardot}{\kern0pt}{\isadigit{0}}}\ {\isacharbackquote}{\kern0pt}\ \isavar{E{\isadigit{2}}{\isachardot}{\kern0pt}{\isadigit{0}}}\ {\isacharequal}{\kern0pt}\ {\isacharbraceleft}{\kern0pt}{\isacharbraceright}{\kern0pt}{\isasymrbrakk}\ {\isasymLongrightarrow}\ \isaconst{sri{\isacharunderscore}{\kern0pt}tab}\ {\isacharparenleft}{\kern0pt}\isaconst{sri{\isacharunderscore}{\kern0pt}mix}\ {\isacharparenleft}{\kern0pt}{\isasymlambda}\isabound{r}{\isachardot}{\kern0pt}\ \isabound{r}\ {\isasymin}\ \isavar{rk{\isadigit{2}}{\isachardot}{\kern0pt}{\isadigit{0}}}\ {\isacharbackquote}{\kern0pt}\ \isavar{E{\isadigit{2}}{\isachardot}{\kern0pt}{\isadigit{0}}}{\isacharparenright}{\kern0pt}\ \isavar{slt{\isadigit{2}}{\isachardot}{\kern0pt}{\isadigit{0}}}\ \isavar{slt{\isadigit{1}}{\isachardot}{\kern0pt}{\isadigit{0}}}{\isacharparenright}{\kern0pt}\ {\isacharparenleft}{\kern0pt}\isaconst{sri{\isacharunderscore}{\kern0pt}mix}\ {\isacharparenleft}{\kern0pt}{\isasymlambda}\isabound{r}{\isachardot}{\kern0pt}\ \isabound{r}\ {\isasymin}\ \isavar{rk{\isadigit{2}}{\isachardot}{\kern0pt}{\isadigit{0}}}\ {\isacharbackquote}{\kern0pt}\ \isavar{E{\isadigit{2}}{\isachardot}{\kern0pt}{\isadigit{0}}}{\isacharparenright}{\kern0pt}\ \isavar{sR{\isadigit{2}}{\isachardot}{\kern0pt}{\isadigit{0}}}\ \isavar{sR{\isadigit{1}}{\isachardot}{\kern0pt}{\isadigit{0}}}{\isacharparenright}{\kern0pt}\ {\isacharparenleft}{\kern0pt}\isavar{E{\isadigit{1}}{\isachardot}{\kern0pt}{\isadigit{0}}}\ {\isasymunion}\ \isavar{E{\isadigit{2}}{\isachardot}{\kern0pt}{\isadigit{0}}}{\isacharparenright}{\kern0pt}\ {\isacharparenleft}{\kern0pt}\isaconst{sri{\isacharunderscore}{\kern0pt}un}\ \isavar{E{\isadigit{2}}{\isachardot}{\kern0pt}{\isadigit{0}}}\ \isavar{ar{\isadigit{1}}{\isachardot}{\kern0pt}{\isadigit{0}}}\ \isavar{ar{\isadigit{2}}{\isachardot}{\kern0pt}{\isadigit{0}}}{\isacharparenright}{\kern0pt}\ {\isacharparenleft}{\kern0pt}\isaconst{sri{\isacharunderscore}{\kern0pt}un}\ \isavar{E{\isadigit{2}}{\isachardot}{\kern0pt}{\isadigit{0}}}\ \isavar{rk{\isadigit{1}}{\isachardot}{\kern0pt}{\isadigit{0}}}\ \isavar{rk{\isadigit{2}}{\isachardot}{\kern0pt}{\isadigit{0}}}{\isacharparenright}{\kern0pt}\ {\isacharparenleft}{\kern0pt}\isaconst{sri{\isacharunderscore}{\kern0pt}un}\ \isavar{E{\isadigit{2}}{\isachardot}{\kern0pt}{\isadigit{0}}}\ \isavar{ante{\isadigit{1}}{\isachardot}{\kern0pt}{\isadigit{0}}}\ \isavar{ante{\isadigit{2}}{\isachardot}{\kern0pt}{\isadigit{0}}}{\isacharparenright}{\kern0pt}}%
}%
\SNIP{Hybrids-Paper-Statements:thm:sri-un-incl1-mix+1-0}{%
\isakeywordONE{thm}\isamarkupfalse%
\ sri{\isacharunderscore}{\kern0pt}un{\isacharunderscore}{\kern0pt}incl{\isadigit{1}}{\isacharunderscore}{\kern0pt}mix%
\isanewline%
}%
\SNIP{Hybrids-Paper-Statements:thm:sri-un-incl1-mix+1-1}{%
\isa{{\isasymlbrakk}\isaconst{sri{\isacharunderscore}{\kern0pt}tab}\ \isavar{slt{\isadigit{1}}{\isachardot}{\kern0pt}{\isadigit{0}}}\ \isavar{sR{\isadigit{1}}{\isachardot}{\kern0pt}{\isadigit{0}}}\ \isavar{E{\isadigit{1}}{\isachardot}{\kern0pt}{\isadigit{0}}}\ \isavar{ar{\isadigit{1}}{\isachardot}{\kern0pt}{\isadigit{0}}}\ \isavar{rk{\isadigit{1}}{\isachardot}{\kern0pt}{\isadigit{0}}}\ \isavar{ante{\isadigit{1}}{\isachardot}{\kern0pt}{\isadigit{0}}}{\isacharsemicolon}{\kern0pt}\ \isaconst{sri{\isacharunderscore}{\kern0pt}tab}\ \isavar{slt{\isadigit{2}}{\isachardot}{\kern0pt}{\isadigit{0}}}\ \isavar{sR{\isadigit{2}}{\isachardot}{\kern0pt}{\isadigit{0}}}\ \isavar{E{\isadigit{2}}{\isachardot}{\kern0pt}{\isadigit{0}}}\ \isavar{ar{\isadigit{2}}{\isachardot}{\kern0pt}{\isadigit{0}}}\ \isavar{rk{\isadigit{2}}{\isachardot}{\kern0pt}{\isadigit{0}}}\ \isavar{ante{\isadigit{2}}{\isachardot}{\kern0pt}{\isadigit{0}}}{\isacharsemicolon}{\kern0pt}\ \isavar{E{\isadigit{1}}{\isachardot}{\kern0pt}{\isadigit{0}}}\ {\isasyminter}\ \isavar{E{\isadigit{2}}{\isachardot}{\kern0pt}{\isadigit{0}}}\ {\isacharequal}{\kern0pt}\ {\isacharbraceleft}{\kern0pt}{\isacharbraceright}{\kern0pt}{\isacharsemicolon}{\kern0pt}\ \isavar{rk{\isadigit{1}}{\isachardot}{\kern0pt}{\isadigit{0}}}\ {\isacharbackquote}{\kern0pt}\ \isavar{E{\isadigit{1}}{\isachardot}{\kern0pt}{\isadigit{0}}}\ {\isasyminter}\ \isavar{rk{\isadigit{2}}{\isachardot}{\kern0pt}{\isadigit{0}}}\ {\isacharbackquote}{\kern0pt}\ \isavar{E{\isadigit{2}}{\isachardot}{\kern0pt}{\isadigit{0}}}\ {\isacharequal}{\kern0pt}\ {\isacharbraceleft}{\kern0pt}{\isacharbraceright}{\kern0pt}{\isasymrbrakk}\ {\isasymLongrightarrow}\ \isaconst{sri{\isacharunderscore}{\kern0pt}incl}\ {\isacharparenleft}{\kern0pt}\isaconst{sri{\isacharunderscore}{\kern0pt}mix}\ {\isacharparenleft}{\kern0pt}{\isasymlambda}\isabound{r}{\isachardot}{\kern0pt}\ \isabound{r}\ {\isasymin}\ \isavar{rk{\isadigit{2}}{\isachardot}{\kern0pt}{\isadigit{0}}}\ {\isacharbackquote}{\kern0pt}\ \isavar{E{\isadigit{2}}{\isachardot}{\kern0pt}{\isadigit{0}}}{\isacharparenright}{\kern0pt}\ \isavar{slt{\isadigit{2}}{\isachardot}{\kern0pt}{\isadigit{0}}}\ \isavar{slt{\isadigit{1}}{\isachardot}{\kern0pt}{\isadigit{0}}}{\isacharparenright}{\kern0pt}\ {\isacharparenleft}{\kern0pt}\isaconst{sri{\isacharunderscore}{\kern0pt}mix}\ {\isacharparenleft}{\kern0pt}{\isasymlambda}\isabound{r}{\isachardot}{\kern0pt}\ \isabound{r}\ {\isasymin}\ \isavar{rk{\isadigit{2}}{\isachardot}{\kern0pt}{\isadigit{0}}}\ {\isacharbackquote}{\kern0pt}\ \isavar{E{\isadigit{2}}{\isachardot}{\kern0pt}{\isadigit{0}}}{\isacharparenright}{\kern0pt}\ \isavar{sR{\isadigit{2}}{\isachardot}{\kern0pt}{\isadigit{0}}}\ \isavar{sR{\isadigit{1}}{\isachardot}{\kern0pt}{\isadigit{0}}}{\isacharparenright}{\kern0pt}\ \isavar{E{\isadigit{1}}{\isachardot}{\kern0pt}{\isadigit{0}}}\ \isavar{ar{\isadigit{1}}{\isachardot}{\kern0pt}{\isadigit{0}}}\ \isavar{rk{\isadigit{1}}{\isachardot}{\kern0pt}{\isadigit{0}}}\ \isavar{ante{\isadigit{1}}{\isachardot}{\kern0pt}{\isadigit{0}}}\ {\isacharparenleft}{\kern0pt}\isavar{E{\isadigit{1}}{\isachardot}{\kern0pt}{\isadigit{0}}}\ {\isasymunion}\ \isavar{E{\isadigit{2}}{\isachardot}{\kern0pt}{\isadigit{0}}}{\isacharparenright}{\kern0pt}\ {\isacharparenleft}{\kern0pt}\isaconst{sri{\isacharunderscore}{\kern0pt}un}\ \isavar{E{\isadigit{2}}{\isachardot}{\kern0pt}{\isadigit{0}}}\ \isavar{ar{\isadigit{1}}{\isachardot}{\kern0pt}{\isadigit{0}}}\ \isavar{ar{\isadigit{2}}{\isachardot}{\kern0pt}{\isadigit{0}}}{\isacharparenright}{\kern0pt}\ {\isacharparenleft}{\kern0pt}\isaconst{sri{\isacharunderscore}{\kern0pt}un}\ \isavar{E{\isadigit{2}}{\isachardot}{\kern0pt}{\isadigit{0}}}\ \isavar{rk{\isadigit{1}}{\isachardot}{\kern0pt}{\isadigit{0}}}\ \isavar{rk{\isadigit{2}}{\isachardot}{\kern0pt}{\isadigit{0}}}{\isacharparenright}{\kern0pt}\ {\isacharparenleft}{\kern0pt}\isaconst{sri{\isacharunderscore}{\kern0pt}un}\ \isavar{E{\isadigit{2}}{\isachardot}{\kern0pt}{\isadigit{0}}}\ \isavar{ante{\isadigit{1}}{\isachardot}{\kern0pt}{\isadigit{0}}}\ \isavar{ante{\isadigit{2}}{\isachardot}{\kern0pt}{\isadigit{0}}}{\isacharparenright}{\kern0pt}}%
}%
\SNIP{Hybrids-Paper-Statements:thm:sri-un-incl2-mix+1-0}{%
\isakeywordONE{thm}\isamarkupfalse%
\ sri{\isacharunderscore}{\kern0pt}un{\isacharunderscore}{\kern0pt}incl{\isadigit{2}}{\isacharunderscore}{\kern0pt}mix%
\isanewline%
}%
\SNIP{Hybrids-Paper-Statements:thm:sri-un-incl2-mix+1-1}{%
\isa{{\isasymlbrakk}\isaconst{sri{\isacharunderscore}{\kern0pt}tab}\ \isavar{slt{\isadigit{1}}{\isachardot}{\kern0pt}{\isadigit{0}}}\ \isavar{sR{\isadigit{1}}{\isachardot}{\kern0pt}{\isadigit{0}}}\ \isavar{E{\isadigit{1}}{\isachardot}{\kern0pt}{\isadigit{0}}}\ \isavar{ar{\isadigit{1}}{\isachardot}{\kern0pt}{\isadigit{0}}}\ \isavar{rk{\isadigit{1}}{\isachardot}{\kern0pt}{\isadigit{0}}}\ \isavar{ante{\isadigit{1}}{\isachardot}{\kern0pt}{\isadigit{0}}}{\isacharsemicolon}{\kern0pt}\ \isaconst{sri{\isacharunderscore}{\kern0pt}tab}\ \isavar{slt{\isadigit{2}}{\isachardot}{\kern0pt}{\isadigit{0}}}\ \isavar{sR{\isadigit{2}}{\isachardot}{\kern0pt}{\isadigit{0}}}\ \isavar{E{\isadigit{2}}{\isachardot}{\kern0pt}{\isadigit{0}}}\ \isavar{ar{\isadigit{2}}{\isachardot}{\kern0pt}{\isadigit{0}}}\ \isavar{rk{\isadigit{2}}{\isachardot}{\kern0pt}{\isadigit{0}}}\ \isavar{ante{\isadigit{2}}{\isachardot}{\kern0pt}{\isadigit{0}}}{\isacharsemicolon}{\kern0pt}\ \isavar{E{\isadigit{1}}{\isachardot}{\kern0pt}{\isadigit{0}}}\ {\isasyminter}\ \isavar{E{\isadigit{2}}{\isachardot}{\kern0pt}{\isadigit{0}}}\ {\isacharequal}{\kern0pt}\ {\isacharbraceleft}{\kern0pt}{\isacharbraceright}{\kern0pt}{\isacharsemicolon}{\kern0pt}\ \isavar{rk{\isadigit{1}}{\isachardot}{\kern0pt}{\isadigit{0}}}\ {\isacharbackquote}{\kern0pt}\ \isavar{E{\isadigit{1}}{\isachardot}{\kern0pt}{\isadigit{0}}}\ {\isasyminter}\ \isavar{rk{\isadigit{2}}{\isachardot}{\kern0pt}{\isadigit{0}}}\ {\isacharbackquote}{\kern0pt}\ \isavar{E{\isadigit{2}}{\isachardot}{\kern0pt}{\isadigit{0}}}\ {\isacharequal}{\kern0pt}\ {\isacharbraceleft}{\kern0pt}{\isacharbraceright}{\kern0pt}{\isasymrbrakk}\ {\isasymLongrightarrow}\ \isaconst{sri{\isacharunderscore}{\kern0pt}incl}\ {\isacharparenleft}{\kern0pt}\isaconst{sri{\isacharunderscore}{\kern0pt}mix}\ {\isacharparenleft}{\kern0pt}{\isasymlambda}\isabound{r}{\isachardot}{\kern0pt}\ \isabound{r}\ {\isasymin}\ \isavar{rk{\isadigit{2}}{\isachardot}{\kern0pt}{\isadigit{0}}}\ {\isacharbackquote}{\kern0pt}\ \isavar{E{\isadigit{2}}{\isachardot}{\kern0pt}{\isadigit{0}}}{\isacharparenright}{\kern0pt}\ \isavar{slt{\isadigit{2}}{\isachardot}{\kern0pt}{\isadigit{0}}}\ \isavar{slt{\isadigit{1}}{\isachardot}{\kern0pt}{\isadigit{0}}}{\isacharparenright}{\kern0pt}\ {\isacharparenleft}{\kern0pt}\isaconst{sri{\isacharunderscore}{\kern0pt}mix}\ {\isacharparenleft}{\kern0pt}{\isasymlambda}\isabound{r}{\isachardot}{\kern0pt}\ \isabound{r}\ {\isasymin}\ \isavar{rk{\isadigit{2}}{\isachardot}{\kern0pt}{\isadigit{0}}}\ {\isacharbackquote}{\kern0pt}\ \isavar{E{\isadigit{2}}{\isachardot}{\kern0pt}{\isadigit{0}}}{\isacharparenright}{\kern0pt}\ \isavar{sR{\isadigit{2}}{\isachardot}{\kern0pt}{\isadigit{0}}}\ \isavar{sR{\isadigit{1}}{\isachardot}{\kern0pt}{\isadigit{0}}}{\isacharparenright}{\kern0pt}\ \isavar{E{\isadigit{2}}{\isachardot}{\kern0pt}{\isadigit{0}}}\ \isavar{ar{\isadigit{2}}{\isachardot}{\kern0pt}{\isadigit{0}}}\ \isavar{rk{\isadigit{2}}{\isachardot}{\kern0pt}{\isadigit{0}}}\ \isavar{ante{\isadigit{2}}{\isachardot}{\kern0pt}{\isadigit{0}}}\ {\isacharparenleft}{\kern0pt}\isavar{E{\isadigit{1}}{\isachardot}{\kern0pt}{\isadigit{0}}}\ {\isasymunion}\ \isavar{E{\isadigit{2}}{\isachardot}{\kern0pt}{\isadigit{0}}}{\isacharparenright}{\kern0pt}\ {\isacharparenleft}{\kern0pt}\isaconst{sri{\isacharunderscore}{\kern0pt}un}\ \isavar{E{\isadigit{2}}{\isachardot}{\kern0pt}{\isadigit{0}}}\ \isavar{ar{\isadigit{1}}{\isachardot}{\kern0pt}{\isadigit{0}}}\ \isavar{ar{\isadigit{2}}{\isachardot}{\kern0pt}{\isadigit{0}}}{\isacharparenright}{\kern0pt}\ {\isacharparenleft}{\kern0pt}\isaconst{sri{\isacharunderscore}{\kern0pt}un}\ \isavar{E{\isadigit{2}}{\isachardot}{\kern0pt}{\isadigit{0}}}\ \isavar{rk{\isadigit{1}}{\isachardot}{\kern0pt}{\isadigit{0}}}\ \isavar{rk{\isadigit{2}}{\isachardot}{\kern0pt}{\isadigit{0}}}{\isacharparenright}{\kern0pt}\ {\isacharparenleft}{\kern0pt}\isaconst{sri{\isacharunderscore}{\kern0pt}un}\ \isavar{E{\isadigit{2}}{\isachardot}{\kern0pt}{\isadigit{0}}}\ \isavar{ante{\isadigit{1}}{\isachardot}{\kern0pt}{\isadigit{0}}}\ \isavar{ante{\isadigit{2}}{\isachardot}{\kern0pt}{\isadigit{0}}}{\isacharparenright}{\kern0pt}}%
}%
\SNIP{Hybrids-Paper-Statements:thm:sri-hostvI+1-0}{%
\isakeywordONE{thm}\isamarkupfalse%
\ sri{\isacharunderscore}{\kern0pt}hostvI%
\isanewline%
}%
\SNIP{Hybrids-Paper-Statements:thm:sri-hostvI+1-1}{%
\isa{{\isasymlbrakk}\isaconst{sri{\isacharunderscore}{\kern0pt}host}\ \isavar{slt}\ \isavar{sR}\ \isavar{E}\ \isavar{ar}\ \isavar{lv}\ \isavar{ante}\ \isavar{X}{\isacharsemicolon}{\kern0pt}\ \isaconst{sri{\isacharunderscore}{\kern0pt}ordv}\ \isavar{slt}\ \isavar{sR}{\isasymrbrakk}\ {\isasymLongrightarrow}\ \isaconst{sri{\isacharunderscore}{\kern0pt}hostv}\ \isavar{slt}\ \isavar{sR}\ \isavar{E}\ \isavar{ar}\ \isavar{lv}\ \isavar{ante}\ \isavar{X}}%
}%
\SNIP{Hybrids-Paper-Statements:thm:sri-bad-not-tab-sound+1-0}{%
\isakeywordONE{thm}\isamarkupfalse%
\ sri{\isacharunderscore}{\kern0pt}bad{\isacharunderscore}{\kern0pt}not{\isacharunderscore}{\kern0pt}tab{\isacharunderscore}{\kern0pt}sound%
\isanewline%
}%
\SNIP{Hybrids-Paper-Statements:thm:sri-bad-not-tab-sound+1-1}{%
\isa{\isaconst{sri{\isacharunderscore}{\kern0pt}ordv}\ \isavar{slt}\ \isavar{sR}\ {\isasymLongrightarrow}\ {\isasymnot}\ \isaconst{sri{\isacharunderscore}{\kern0pt}tab}\ \isavar{slt}\ \isavar{sR}\ {\isacharbraceleft}{\kern0pt}{\isadigit{1}}{\isadigit{0}}{\isacharbraceright}{\kern0pt}\ {\isacharparenleft}{\kern0pt}{\isasymlambda}{\isacharunderscore}{\kern0pt}{\isachardot}{\kern0pt}\ {\isadigit{1}}{\isacharparenright}{\kern0pt}\ \isavar{lv}\ \isaconst{sri{\isacharunderscore}{\kern0pt}bad{\isacharunderscore}{\kern0pt}ante}}%
}%
\SNIP{Hybrids-Paper-Statements:thm:rku-tab-rev+1-0}{%
\isakeywordONE{thm}\isamarkupfalse%
\ rku{\isacharunderscore}{\kern0pt}tab{\isacharunderscore}{\kern0pt}rev%
\isanewline%
}%
\SNIP{Hybrids-Paper-Statements:thm:rku-tab-rev+1-1}{%
\isa{\isaconst{sri{\isacharunderscore}{\kern0pt}tab{\isacharunderscore}{\kern0pt}rev}\ \isaconst{sri{\isacharunderscore}{\kern0pt}nlt}\ \isaconst{sri{\isacharunderscore}{\kern0pt}nR}\ \isaconst{rku{\isacharunderscore}{\kern0pt}E}\ \isaconst{rku{\isacharunderscore}{\kern0pt}ar}\ \isaconst{rku{\isacharunderscore}{\kern0pt}lv}\ \isaconst{rku{\isacharunderscore}{\kern0pt}ante}\ {\isacharparenleft}{\kern0pt}{\isasymlambda}\isabound{x}\ \isabound{y}{\isachardot}{\kern0pt}\ \isaconst{rku{\isacharunderscore}{\kern0pt}ar}\ \isabound{x}{\isacharparenright}{\kern0pt}\ {\isacharparenleft}{\kern0pt}{\isasymlambda}\isabound{x}\ \isabound{y}{\isachardot}{\kern0pt}\ {\isasymlbrace}\isaconst{rku{\isacharunderscore}{\kern0pt}ante}\ \isabound{x}\ {\isacharparenleft}{\kern0pt}\isaconst{decode}\ \isabound{y}{\isacharparenright}{\kern0pt}{\isasymrbrace}{\isacharparenright}{\kern0pt}}%
}%
\SNIP{Hybrids-Paper-Statements:thm:grk-tab-rev+1-0}{%
\isakeywordONE{thm}\isamarkupfalse%
\ grk{\isacharunderscore}{\kern0pt}tab{\isacharunderscore}{\kern0pt}rev%
\isanewline%
}%
\SNIP{Hybrids-Paper-Statements:thm:grk-tab-rev+1-1}{%
\isa{\isaconst{sri{\isacharunderscore}{\kern0pt}tab{\isacharunderscore}{\kern0pt}rev}\ \isaconst{sri{\isacharunderscore}{\kern0pt}nlt}\ \isaconst{sri{\isacharunderscore}{\kern0pt}nR}\ \isaconst{grk{\isacharunderscore}{\kern0pt}E}\ \isaconst{grk{\isacharunderscore}{\kern0pt}ar}\ \isaconst{grk{\isacharunderscore}{\kern0pt}lv}\ \isaconst{grk{\isacharunderscore}{\kern0pt}ante}\ \isaconst{grk{\isacharunderscore}{\kern0pt}arC}\ \isaconst{grk{\isacharunderscore}{\kern0pt}anteC}}%
}%
\SNIP{Hybrids-Paper-Statements:context:sri-sound+1-0}{%
\isakeywordONE{context}\isamarkupfalse%
\ sri{\isacharunderscore}{\kern0pt}sound%
}%
\SNIP{Hybrids-Paper-Statements:thm:sri-prf-sound+1-0}{%
\isakeywordONE{thm}\isamarkupfalse%
\ sri{\isacharunderscore}{\kern0pt}prf{\isacharunderscore}{\kern0pt}sound%
\isanewline%
}%
\SNIP{Hybrids-Paper-Statements:thm:sri-prf-sound+1-1}{%
\isa{{\isasymlbrakk}\isaconst{sri{\isacharunderscore}{\kern0pt}sound}\ \isavar{slt}\ \isavar{sR}\ \isavar{E}\ \isavar{ar}\ \isavar{lv}\ \isavar{ante}\ \isavar{X}{\isacharsemicolon}{\kern0pt}\ \isaconst{prf{\isacharunderscore}{\kern0pt}derives{\isachardot}{\kern0pt}valid}\ {\isacharparenleft}{\kern0pt}\isaconst{sri{\isacharunderscore}{\kern0pt}host{\isachardot}{\kern0pt}sri{\isacharunderscore}{\kern0pt}derives}\ \isavar{E}\ \isavar{ar}\ \isavar{ante}\ \isavar{X}\ {\isacharparenleft}{\kern0pt}{\isasymlambda}{\isacharunderscore}{\kern0pt}\ {\isacharunderscore}{\kern0pt}{\isachardot}{\kern0pt}\ {\isacharbrackleft}{\kern0pt}{\isacharbrackright}{\kern0pt}{\isacharparenright}{\kern0pt}{\isacharparenright}{\kern0pt}\ \isavar{P}{\isacharsemicolon}{\kern0pt}\ \isavar{P}\ {\isasymC}{\isasymlbrakk}\isavar{H}\ {\isasymturnstile}\ \isavar{c}{\isasymrbrakk}{\isacharsemicolon}{\kern0pt}\ \isaconst{wfcW}\ {\isacharparenleft}{\kern0pt}\isaconst{wftx}\ \isavar{E}{\isacharparenright}{\kern0pt}\ \isavar{H}{\isasymrbrakk}\ {\isasymLongrightarrow}\ \isaconst{sri{\isacharunderscore}{\kern0pt}host{\isachardot}{\kern0pt}sri{\isacharunderscore}{\kern0pt}owsjt}\ \isavar{slt}\ \isavar{E}\ \isavar{ar}\ \isavar{lv}\ \isavar{ante}\ \isavar{X}\ {\isacharparenleft}{\kern0pt}{\isasymlambda}{\isacharunderscore}{\kern0pt}\ {\isacharunderscore}{\kern0pt}{\isachardot}{\kern0pt}\ {\isacharbrackleft}{\kern0pt}{\isacharbrackright}{\kern0pt}{\isacharparenright}{\kern0pt}\ \isavar{H}\ \isavar{c}}%
}%
\SNIP{Hybrids-Paper-Statements:thm:sri-true-iff+1-0}{%
\isakeywordONE{thm}\isamarkupfalse%
\ sri{\isacharunderscore}{\kern0pt}true{\isacharunderscore}{\kern0pt}iff%
\isanewline%
}%
\SNIP{Hybrids-Paper-Statements:thm:sri-true-iff+1-1}{%
\isa{{\isasymlbrakk}\isaconst{sri{\isacharunderscore}{\kern0pt}sound}\ \isavar{slt}\ \isavar{sR}\ \isavar{E}\ \isavar{ar}\ \isavar{lv}\ \isavar{ante}\ \isavar{X}{\isacharsemicolon}{\kern0pt}\ \isaconst{wftx}\ \isavar{E}\ \isavar{c}{\isasymrbrakk}\ {\isasymLongrightarrow}\ \isaconst{prf{\isacharunderscore}{\kern0pt}derives{\isachardot}{\kern0pt}entails}\ {\isacharparenleft}{\kern0pt}\isaconst{sri{\isacharunderscore}{\kern0pt}host{\isachardot}{\kern0pt}sri{\isacharunderscore}{\kern0pt}derives}\ \isavar{E}\ \isavar{ar}\ \isavar{ante}\ \isavar{X}\ {\isacharparenleft}{\kern0pt}{\isasymlambda}{\isacharunderscore}{\kern0pt}\ {\isacharunderscore}{\kern0pt}{\isachardot}{\kern0pt}\ {\isacharbrackleft}{\kern0pt}{\isacharbrackright}{\kern0pt}{\isacharparenright}{\kern0pt}{\isacharparenright}{\kern0pt}\ {\isasymemptyset}\ \isavar{c}\ {\isacharequal}{\kern0pt}\ {\isacharparenleft}{\kern0pt}{\isasymexists}\isabound{s}{\isachardot}{\kern0pt}\ \isaconst{sri{\isacharunderscore}{\kern0pt}host{\isachardot}{\kern0pt}rko}\ \isavar{E}\ \isavar{ar}\ \isavar{lv}\ \isavar{ante}\ \isavar{X}\ {\isacharparenleft}{\kern0pt}{\isasymlambda}{\isacharunderscore}{\kern0pt}\ {\isacharunderscore}{\kern0pt}{\isachardot}{\kern0pt}\ {\isacharbrackleft}{\kern0pt}{\isacharbrackright}{\kern0pt}{\isacharparenright}{\kern0pt}\ {\isacharparenleft}{\kern0pt}\isaconst{sri{\isacharunderscore}{\kern0pt}host{\isachardot}{\kern0pt}sri{\isacharunderscore}{\kern0pt}L}\ \isavar{slt}\ \isavar{E}\ \isavar{ar}\ \isavar{lv}\ \isavar{ante}\ \isavar{X}\ {\isacharparenleft}{\kern0pt}{\isasymlambda}{\isacharunderscore}{\kern0pt}\ {\isacharunderscore}{\kern0pt}{\isachardot}{\kern0pt}\ {\isacharbrackleft}{\kern0pt}{\isacharbrackright}{\kern0pt}{\isacharparenright}{\kern0pt}{\isacharparenright}{\kern0pt}\ {\isacharparenleft}{\kern0pt}{\isasymlambda}{\isacharunderscore}{\kern0pt}{\isachardot}{\kern0pt}\ \isaconst{True}{\isacharparenright}{\kern0pt}\ \isabound{s}\ \isavar{c}\ {\isasymlbrace}\isaconst{True}{\isasymrbrace}{\isacharparenright}{\kern0pt}}%
}%
\SNIP{Hybrids-Paper-Statements:thm:sri-consistent+1-0}{%
\isakeywordONE{thm}\isamarkupfalse%
\ sri{\isacharunderscore}{\kern0pt}consistent%
\isanewline%
}%
\SNIP{Hybrids-Paper-Statements:thm:sri-consistent+1-1}{%
\isa{\isaconst{sri{\isacharunderscore}{\kern0pt}sound}\ \isavar{slt}\ \isavar{sR}\ \isavar{E}\ \isavar{ar}\ \isavar{lv}\ \isavar{ante}\ \isavar{X}\ {\isasymLongrightarrow}\ {\isasymnot}\ \isaconst{prf{\isacharunderscore}{\kern0pt}derives{\isachardot}{\kern0pt}entails}\ {\isacharparenleft}{\kern0pt}\isaconst{sri{\isacharunderscore}{\kern0pt}host{\isachardot}{\kern0pt}sri{\isacharunderscore}{\kern0pt}derives}\ \isavar{E}\ \isavar{ar}\ \isavar{ante}\ \isavar{X}\ {\isacharparenleft}{\kern0pt}{\isasymlambda}{\isacharunderscore}{\kern0pt}\ {\isacharunderscore}{\kern0pt}{\isachardot}{\kern0pt}\ {\isacharbrackleft}{\kern0pt}{\isacharbrackright}{\kern0pt}{\isacharparenright}{\kern0pt}{\isacharparenright}{\kern0pt}\ {\isasymemptyset}\ {\isacharparenleft}{\kern0pt}\isactrlbold {\isadigit{0}}\ \isactrlbold {\isacharequal}{\kern0pt}\ \isactrlbold n{\isadigit{1}}{\isacharparenright}{\kern0pt}}%
}%
\SNIP{Hybrids-Paper-Statements:thm:sri-no-contra+1-0}{%
\isakeywordONE{thm}\isamarkupfalse%
\ sri{\isacharunderscore}{\kern0pt}no{\isacharunderscore}{\kern0pt}contra%
\isanewline%
}%
\SNIP{Hybrids-Paper-Statements:thm:sri-no-contra+1-1}{%
\isa{{\isasymlbrakk}\isaconst{sri{\isacharunderscore}{\kern0pt}sound}\ \isavar{slt}\ \isavar{sR}\ \isavar{E}\ \isavar{ar}\ \isavar{lv}\ \isavar{ante}\ \isavar{X}{\isacharsemicolon}{\kern0pt}\ \isaconst{prf{\isacharunderscore}{\kern0pt}derives{\isachardot}{\kern0pt}entails}\ {\isacharparenleft}{\kern0pt}\isaconst{sri{\isacharunderscore}{\kern0pt}host{\isachardot}{\kern0pt}sri{\isacharunderscore}{\kern0pt}derives}\ \isavar{E}\ \isavar{ar}\ \isavar{ante}\ \isavar{X}\ {\isacharparenleft}{\kern0pt}{\isasymlambda}{\isacharunderscore}{\kern0pt}\ {\isacharunderscore}{\kern0pt}{\isachardot}{\kern0pt}\ {\isacharbrackleft}{\kern0pt}{\isacharbrackright}{\kern0pt}{\isacharparenright}{\kern0pt}{\isacharparenright}{\kern0pt}\ {\isasymemptyset}\ \isavar{c}{\isacharsemicolon}{\kern0pt}\ \isaconst{prf{\isacharunderscore}{\kern0pt}derives{\isachardot}{\kern0pt}entails}\ {\isacharparenleft}{\kern0pt}\isaconst{sri{\isacharunderscore}{\kern0pt}host{\isachardot}{\kern0pt}sri{\isacharunderscore}{\kern0pt}derives}\ \isavar{E}\ \isavar{ar}\ \isavar{ante}\ \isavar{X}\ {\isacharparenleft}{\kern0pt}{\isasymlambda}{\isacharunderscore}{\kern0pt}\ {\isacharunderscore}{\kern0pt}{\isachardot}{\kern0pt}\ {\isacharbrackleft}{\kern0pt}{\isacharbrackright}{\kern0pt}{\isacharparenright}{\kern0pt}{\isacharparenright}{\kern0pt}\ {\isasymemptyset}\ {\isacharparenleft}{\kern0pt}\isactrlbold {\isasymnot}\isavar{c}{\isacharparenright}{\kern0pt}{\isasymrbrakk}\ {\isasymLongrightarrow}\ \isaconst{False}}%
}%
\SNIP{Hybrids-Paper-Statements:thm:sri-disj-prop+1-0}{%
\isakeywordONE{thm}\isamarkupfalse%
\ sri{\isacharunderscore}{\kern0pt}disj{\isacharunderscore}{\kern0pt}prop%
\isanewline%
}%
\SNIP{Hybrids-Paper-Statements:thm:sri-disj-prop+1-1}{%
\isa{{\isasymlbrakk}\isaconst{sri{\isacharunderscore}{\kern0pt}sound}\ \isavar{slt}\ \isavar{sR}\ \isavar{E}\ \isavar{ar}\ \isavar{lv}\ \isavar{ante}\ \isavar{X}{\isacharsemicolon}{\kern0pt}\ \isaconst{prf{\isacharunderscore}{\kern0pt}derives{\isachardot}{\kern0pt}entails}\ {\isacharparenleft}{\kern0pt}\isaconst{sri{\isacharunderscore}{\kern0pt}host{\isachardot}{\kern0pt}sri{\isacharunderscore}{\kern0pt}derives}\ \isavar{E}\ \isavar{ar}\ \isavar{ante}\ \isavar{X}\ {\isacharparenleft}{\kern0pt}{\isasymlambda}{\isacharunderscore}{\kern0pt}\ {\isacharunderscore}{\kern0pt}{\isachardot}{\kern0pt}\ {\isacharbrackleft}{\kern0pt}{\isacharbrackright}{\kern0pt}{\isacharparenright}{\kern0pt}{\isacharparenright}{\kern0pt}\ {\isasymemptyset}\ {\isacharparenleft}{\kern0pt}\isavar{a}\ \isactrlbold {\isasymor}\ \isavar{b}{\isacharparenright}{\kern0pt}{\isasymrbrakk}\ {\isasymLongrightarrow}\ \isaconst{prf{\isacharunderscore}{\kern0pt}derives{\isachardot}{\kern0pt}entails}\ {\isacharparenleft}{\kern0pt}\isaconst{sri{\isacharunderscore}{\kern0pt}host{\isachardot}{\kern0pt}sri{\isacharunderscore}{\kern0pt}derives}\ \isavar{E}\ \isavar{ar}\ \isavar{ante}\ \isavar{X}\ {\isacharparenleft}{\kern0pt}{\isasymlambda}{\isacharunderscore}{\kern0pt}\ {\isacharunderscore}{\kern0pt}{\isachardot}{\kern0pt}\ {\isacharbrackleft}{\kern0pt}{\isacharbrackright}{\kern0pt}{\isacharparenright}{\kern0pt}{\isacharparenright}{\kern0pt}\ {\isasymemptyset}\ \isavar{a}\ {\isasymor}\ \isaconst{prf{\isacharunderscore}{\kern0pt}derives{\isachardot}{\kern0pt}entails}\ {\isacharparenleft}{\kern0pt}\isaconst{sri{\isacharunderscore}{\kern0pt}host{\isachardot}{\kern0pt}sri{\isacharunderscore}{\kern0pt}derives}\ \isavar{E}\ \isavar{ar}\ \isavar{ante}\ \isavar{X}\ {\isacharparenleft}{\kern0pt}{\isasymlambda}{\isacharunderscore}{\kern0pt}\ {\isacharunderscore}{\kern0pt}{\isachardot}{\kern0pt}\ {\isacharbrackleft}{\kern0pt}{\isacharbrackright}{\kern0pt}{\isacharparenright}{\kern0pt}{\isacharparenright}{\kern0pt}\ {\isasymemptyset}\ \isavar{b}}%
}%
\SNIP{Hybrids-Paper-Statements:thm:sri-not-all-witness+1-0}{%
\isakeywordONE{thm}\isamarkupfalse%
\ sri{\isacharunderscore}{\kern0pt}not{\isacharunderscore}{\kern0pt}all{\isacharunderscore}{\kern0pt}witness%
\isanewline%
}%
\SNIP{Hybrids-Paper-Statements:thm:sri-not-all-witness+1-1}{%
\isa{{\isasymlbrakk}\isaconst{sri{\isacharunderscore}{\kern0pt}sound}\ \isavar{slt}\ \isavar{sR}\ \isavar{E}\ \isavar{ar}\ \isavar{lv}\ \isavar{ante}\ \isavar{X}{\isacharsemicolon}{\kern0pt}\ \isaconst{prf{\isacharunderscore}{\kern0pt}derives{\isachardot}{\kern0pt}entails}\ {\isacharparenleft}{\kern0pt}\isaconst{sri{\isacharunderscore}{\kern0pt}host{\isachardot}{\kern0pt}sri{\isacharunderscore}{\kern0pt}derives}\ \isavar{E}\ \isavar{ar}\ \isavar{ante}\ \isavar{X}\ {\isacharparenleft}{\kern0pt}{\isasymlambda}{\isacharunderscore}{\kern0pt}\ {\isacharunderscore}{\kern0pt}{\isachardot}{\kern0pt}\ {\isacharbrackleft}{\kern0pt}{\isacharbrackright}{\kern0pt}{\isacharparenright}{\kern0pt}{\isacharparenright}{\kern0pt}\ {\isasymemptyset}\ {\isacharparenleft}{\kern0pt}\isactrlbold {\isasymnot}\isactrlbold A\ \isactrlbold {\isasymcdot}\ \isavar{u}{\isacharparenright}{\kern0pt}{\isasymrbrakk}\ {\isasymLongrightarrow}\ {\isasymexists}\isabound{n}{\isachardot}{\kern0pt}\ \isaconst{prf{\isacharunderscore}{\kern0pt}derives{\isachardot}{\kern0pt}entails}\ {\isacharparenleft}{\kern0pt}\isaconst{sri{\isacharunderscore}{\kern0pt}host{\isachardot}{\kern0pt}sri{\isacharunderscore}{\kern0pt}derives}\ \isavar{E}\ \isavar{ar}\ \isavar{ante}\ \isavar{X}\ {\isacharparenleft}{\kern0pt}{\isasymlambda}{\isacharunderscore}{\kern0pt}\ {\isacharunderscore}{\kern0pt}{\isachardot}{\kern0pt}\ {\isacharbrackleft}{\kern0pt}{\isacharbrackright}{\kern0pt}{\isacharparenright}{\kern0pt}{\isacharparenright}{\kern0pt}\ {\isasymemptyset}\ {\isacharparenleft}{\kern0pt}\isactrlbold {\isasymnot}\isavar{u}\ \isactrlbold {\isasymcdot}\ {\isacharparenleft}{\kern0pt}\isactrlbold n\isabound{n}{\isacharparenright}{\kern0pt}{\isacharparenright}{\kern0pt}}%
}%
\SNIP{Hybrids-Paper-Statements:thm:sri-ri-iff+1-0}{%
\isakeywordONE{thm}\isamarkupfalse%
\ sri{\isacharunderscore}{\kern0pt}ri{\isacharunderscore}{\kern0pt}iff%
\isanewline%
}%
\SNIP{Hybrids-Paper-Statements:thm:sri-ri-iff+1-1}{%
\isa{{\isasymlbrakk}\isaconst{sri{\isacharunderscore}{\kern0pt}sound}\ \isavar{slt}\ \isavar{sR}\ \isavar{E}\ \isavar{ar}\ \isavar{lv}\ \isavar{ante}\ \isavar{X}{\isacharsemicolon}{\kern0pt}\ \isavar{k}\ {\isasymin}\ \isavar{E}{\isacharsemicolon}{\kern0pt}\ \isaconst{length}\ \isavar{ns}\ {\isacharequal}{\kern0pt}\ \isavar{ar}\ \isavar{k}{\isasymrbrakk}\ {\isasymLongrightarrow}\ \isaconst{prf{\isacharunderscore}{\kern0pt}derives{\isachardot}{\kern0pt}entails}\ {\isacharparenleft}{\kern0pt}\isaconst{sri{\isacharunderscore}{\kern0pt}host{\isachardot}{\kern0pt}sri{\isacharunderscore}{\kern0pt}derives}\ \isavar{E}\ \isavar{ar}\ \isavar{ante}\ \isavar{X}\ {\isacharparenleft}{\kern0pt}{\isasymlambda}{\isacharunderscore}{\kern0pt}\ {\isacharunderscore}{\kern0pt}{\isachardot}{\kern0pt}\ {\isacharbrackleft}{\kern0pt}{\isacharbrackright}{\kern0pt}{\isacharparenright}{\kern0pt}{\isacharparenright}{\kern0pt}\ {\isasymemptyset}\ {\isacharparenleft}{\kern0pt}\isaconst{sri{\isacharunderscore}{\kern0pt}F}\ \isavar{k}\ {\isacharparenleft}{\kern0pt}\isaconst{map}\ \isaconst{trm{\isacharunderscore}{\kern0pt}num}\ \isavar{ns}{\isacharparenright}{\kern0pt}\ \isavar{b}{\isacharparenright}{\kern0pt}\ {\isacharequal}{\kern0pt}\ \isaconst{prf{\isacharunderscore}{\kern0pt}derives{\isachardot}{\kern0pt}entails}\ {\isacharparenleft}{\kern0pt}\isaconst{sri{\isacharunderscore}{\kern0pt}host{\isachardot}{\kern0pt}sri{\isacharunderscore}{\kern0pt}derives}\ \isavar{E}\ \isavar{ar}\ \isavar{ante}\ \isavar{X}\ {\isacharparenleft}{\kern0pt}{\isasymlambda}{\isacharunderscore}{\kern0pt}\ {\isacharunderscore}{\kern0pt}{\isachardot}{\kern0pt}\ {\isacharbrackleft}{\kern0pt}{\isacharbrackright}{\kern0pt}{\isacharparenright}{\kern0pt}{\isacharparenright}{\kern0pt}\ {\isacharbraceleft}{\kern0pt}{\isacharbar}{\kern0pt}\isavar{ante}\ \isavar{k}\ {\isacharparenleft}{\kern0pt}\isaconst{map}\ \isaconst{trm{\isacharunderscore}{\kern0pt}num}\ \isavar{ns}{\isacharparenright}{\kern0pt}{\isacharbar}{\kern0pt}{\isacharbraceright}{\kern0pt}\ \isavar{b}}%
}%
\SNIP{Hybrids-Paper-Statements:thm:sri-ri-not-refuted+1-0}{%
\isakeywordONE{thm}\isamarkupfalse%
\ sri{\isacharunderscore}{\kern0pt}ri{\isacharunderscore}{\kern0pt}not{\isacharunderscore}{\kern0pt}refuted%
\isanewline%
}%
\SNIP{Hybrids-Paper-Statements:thm:sri-ri-not-refuted+1-1}{%
\isa{{\isasymlbrakk}\isaconst{sri{\isacharunderscore}{\kern0pt}sound}\ \isavar{slt}\ \isavar{sR}\ \isavar{E}\ \isavar{ar}\ \isavar{lv}\ \isavar{ante}\ \isavar{X}{\isacharsemicolon}{\kern0pt}\ \isavar{k}\ {\isasymin}\ \isavar{E}{\isasymrbrakk}\ {\isasymLongrightarrow}\ {\isasymnot}\ \isaconst{prf{\isacharunderscore}{\kern0pt}derives{\isachardot}{\kern0pt}entails}\ {\isacharparenleft}{\kern0pt}\isaconst{sri{\isacharunderscore}{\kern0pt}host{\isachardot}{\kern0pt}sri{\isacharunderscore}{\kern0pt}derives}\ \isavar{E}\ \isavar{ar}\ \isavar{ante}\ \isavar{X}\ {\isacharparenleft}{\kern0pt}{\isasymlambda}{\isacharunderscore}{\kern0pt}\ {\isacharunderscore}{\kern0pt}{\isachardot}{\kern0pt}\ {\isacharbrackleft}{\kern0pt}{\isacharbrackright}{\kern0pt}{\isacharparenright}{\kern0pt}{\isacharparenright}{\kern0pt}\ {\isasymemptyset}\ {\isacharparenleft}{\kern0pt}\isactrlbold {\isasymnot}\isaconst{sri{\isacharunderscore}{\kern0pt}F}\ \isavar{k}\ \isavar{ts}\ \isavar{b}{\isacharparenright}{\kern0pt}}%
}%
\SNIP{Hybrids-Paper-Statements:thm:sri-pg+1-0}{%
\isakeywordONE{thm}\isamarkupfalse%
\ sri{\isacharunderscore}{\kern0pt}pg%
\isanewline%
}%
\SNIP{Hybrids-Paper-Statements:thm:sri-pg+1-1}{%
\isa{\isaconst{sri{\isacharunderscore}{\kern0pt}sound}\ \isavar{slt}\ \isavar{sR}\ \isavar{E}\ \isavar{ar}\ \isavar{lv}\ \isavar{ante}\ \isavar{X}\ {\isasymLongrightarrow}\ \isaconst{sri{\isacharunderscore}{\kern0pt}cert{\isacharunderscore}{\kern0pt}iface}\ {\isacharparenleft}{\kern0pt}\isaconst{prf{\isacharunderscore}{\kern0pt}derives{\isachardot}{\kern0pt}entails}\ {\isacharparenleft}{\kern0pt}\isaconst{sri{\isacharunderscore}{\kern0pt}host{\isachardot}{\kern0pt}sri{\isacharunderscore}{\kern0pt}derives}\ \isavar{E}\ \isavar{ar}\ \isavar{ante}\ \isavar{X}\ {\isacharparenleft}{\kern0pt}{\isasymlambda}{\isacharunderscore}{\kern0pt}\ {\isacharunderscore}{\kern0pt}{\isachardot}{\kern0pt}\ {\isacharbrackleft}{\kern0pt}{\isacharbrackright}{\kern0pt}{\isacharparenright}{\kern0pt}{\isacharparenright}{\kern0pt}{\isacharparenright}{\kern0pt}\ {\isacharparenleft}{\kern0pt}\isaconst{prf{\isacharunderscore}{\kern0pt}derives{\isachardot}{\kern0pt}entails}\ {\isacharparenleft}{\kern0pt}\isaconst{sri{\isacharunderscore}{\kern0pt}host{\isachardot}{\kern0pt}sri{\isacharunderscore}{\kern0pt}derives}\ \isavar{E}\ \isavar{ar}\ \isavar{ante}\ \isavar{X}\ {\isacharparenleft}{\kern0pt}{\isasymlambda}{\isacharunderscore}{\kern0pt}\ {\isacharunderscore}{\kern0pt}{\isachardot}{\kern0pt}\ {\isacharbrackleft}{\kern0pt}{\isacharbrackright}{\kern0pt}{\isacharparenright}{\kern0pt}{\isacharparenright}{\kern0pt}\ {\isasymemptyset}{\isacharparenright}{\kern0pt}\ {\isacharparenleft}{\kern0pt}{\isasymlambda}\isabound{c}{\isachardot}{\kern0pt}\ \isaconst{prf{\isacharunderscore}{\kern0pt}derives{\isachardot}{\kern0pt}entails}\ {\isacharparenleft}{\kern0pt}\isaconst{sri{\isacharunderscore}{\kern0pt}host{\isachardot}{\kern0pt}sri{\isacharunderscore}{\kern0pt}derives}\ \isavar{E}\ \isavar{ar}\ \isavar{ante}\ \isavar{X}\ {\isacharparenleft}{\kern0pt}{\isasymlambda}{\isacharunderscore}{\kern0pt}\ {\isacharunderscore}{\kern0pt}{\isachardot}{\kern0pt}\ {\isacharbrackleft}{\kern0pt}{\isacharbrackright}{\kern0pt}{\isacharparenright}{\kern0pt}{\isacharparenright}{\kern0pt}\ {\isasymemptyset}\ {\isacharparenleft}{\kern0pt}\isactrlbold {\isasymnot}\isabound{c}{\isacharparenright}{\kern0pt}{\isacharparenright}{\kern0pt}}%
}%
\SNIP{Hybrids-Paper-Statements:thm:sri-base-gsem-sound+1-0}{%
\isakeywordONE{thm}\isamarkupfalse%
\ sri{\isacharunderscore}{\kern0pt}base{\isacharunderscore}{\kern0pt}gsem{\isacharunderscore}{\kern0pt}sound%
\isanewline%
}%
\SNIP{Hybrids-Paper-Statements:thm:sri-base-gsem-sound+1-1}{%
\isa{\isaconst{sri{\isacharunderscore}{\kern0pt}sound}\ \isavar{slt}\ \isavar{sR}\ \isavar{E}\ \isavar{ar}\ \isavar{lv}\ \isavar{ante}\ \isavar{X}\ {\isasymLongrightarrow}\ \isaconst{gsem{\isacharunderscore}{\kern0pt}sound}\ {\isacharparenleft}{\kern0pt}\isaconst{sri{\isacharunderscore}{\kern0pt}host{\isachardot}{\kern0pt}sri{\isacharunderscore}{\kern0pt}bS}\ \isavar{E}\ \isavar{ar}\ \isavar{ante}\ \isavar{X}\ {\isacharparenleft}{\kern0pt}{\isasymlambda}{\isacharunderscore}{\kern0pt}\ {\isacharunderscore}{\kern0pt}{\isachardot}{\kern0pt}\ {\isacharbrackleft}{\kern0pt}{\isacharbrackright}{\kern0pt}{\isacharparenright}{\kern0pt}{\isacharparenright}{\kern0pt}\ {\isacharparenleft}{\kern0pt}\isaconst{sri{\isacharunderscore}{\kern0pt}host{\isachardot}{\kern0pt}sri{\isacharunderscore}{\kern0pt}bstep}\ \isavar{E}\ \isavar{ar}\ \isavar{ante}\ \isavar{X}\ {\isacharparenleft}{\kern0pt}{\isasymlambda}{\isacharunderscore}{\kern0pt}\ {\isacharunderscore}{\kern0pt}{\isachardot}{\kern0pt}\ {\isacharbrackleft}{\kern0pt}{\isacharbrackright}{\kern0pt}{\isacharparenright}{\kern0pt}{\isacharparenright}{\kern0pt}}%
}%
\SNIP{Hybrids-Paper-Statements:thm:sri-cfix-not-N+1-0}{%
\isakeywordONE{thm}\isamarkupfalse%
\ sri{\isacharunderscore}{\kern0pt}cfix{\isacharunderscore}{\kern0pt}not{\isacharunderscore}{\kern0pt}N%
\isanewline%
}%
\SNIP{Hybrids-Paper-Statements:thm:sri-cfix-not-N+1-1}{%
\isa{{\isasymlbrakk}\isaconst{sri{\isacharunderscore}{\kern0pt}sound}\ \isavar{slt}\ \isavar{sR}\ \isavar{E}\ \isavar{ar}\ \isavar{lv}\ \isavar{ante}\ \isavar{X}{\isacharsemicolon}{\kern0pt}\ \isavar{k}\ {\isasymin}\ \isavar{E}{\isacharsemicolon}{\kern0pt}\ \isavar{ar}\ \isavar{k}\ {\isacharequal}{\kern0pt}\ {\isadigit{1}}{\isasymrbrakk}\ {\isasymLongrightarrow}\ {\isasymnot}\ \isaconst{prf{\isacharunderscore}{\kern0pt}derives{\isachardot}{\kern0pt}entails}\ {\isacharparenleft}{\kern0pt}\isaconst{sri{\isacharunderscore}{\kern0pt}host{\isachardot}{\kern0pt}sri{\isacharunderscore}{\kern0pt}derives}\ \isavar{E}\ \isavar{ar}\ \isavar{ante}\ \isavar{X}\ {\isacharparenleft}{\kern0pt}{\isasymlambda}{\isacharunderscore}{\kern0pt}\ {\isacharunderscore}{\kern0pt}{\isachardot}{\kern0pt}\ {\isacharbrackleft}{\kern0pt}{\isacharbrackright}{\kern0pt}{\isacharparenright}{\kern0pt}{\isacharparenright}{\kern0pt}\ {\isasymemptyset}\ {\isacharparenleft}{\kern0pt}\isaconst{sri{\isacharunderscore}{\kern0pt}cfix}\ \isavar{k}\ \isactrlbold N{\isacharparenright}{\kern0pt}}%
}%
\SNIP{Hybrids-Paper-Statements:thm:rkr-diagK-iff+1-0}{%
\isakeywordONE{thm}\isamarkupfalse%
\ rkr{\isacharunderscore}{\kern0pt}diagK{\isacharunderscore}{\kern0pt}iff%
\isanewline%
}%
\SNIP{Hybrids-Paper-Statements:thm:rkr-diagK-iff+1-1}{%
\isa{\isaconst{sri{\isacharunderscore}{\kern0pt}sound}\ \isavar{slt}\ \isavar{sR}\ \isavar{E}\ \isavar{ar}\ \isavar{lv}\ \isavar{ante}\ \isavar{X}\ {\isasymLongrightarrow}\ {\isacharparenleft}{\kern0pt}\isavar{x}\ {\isasymin}\ \isaconst{diagK}{\isacharparenright}{\kern0pt}\ {\isacharequal}{\kern0pt}\ \isaconst{prf{\isacharunderscore}{\kern0pt}derives{\isachardot}{\kern0pt}entails}\ {\isacharparenleft}{\kern0pt}\isaconst{sri{\isacharunderscore}{\kern0pt}host{\isachardot}{\kern0pt}sri{\isacharunderscore}{\kern0pt}derives}\ \isavar{E}\ \isavar{ar}\ \isavar{ante}\ \isavar{X}\ {\isacharparenleft}{\kern0pt}{\isasymlambda}{\isacharunderscore}{\kern0pt}\ {\isacharunderscore}{\kern0pt}{\isachardot}{\kern0pt}\ {\isacharbrackleft}{\kern0pt}{\isacharbrackright}{\kern0pt}{\isacharparenright}{\kern0pt}{\isacharparenright}{\kern0pt}\ {\isasymemptyset}\ {\isacharparenleft}{\kern0pt}\isactrlbold {\isasymnot}\isaconst{ouniv}\ \isavar{x}{\isacharparenright}{\kern0pt}}%
}%
\SNIP{Hybrids-Paper-Statements:thm:rkr-not-recs+1-0}{%
\isakeywordONE{thm}\isamarkupfalse%
\ rkr{\isacharunderscore}{\kern0pt}not{\isacharunderscore}{\kern0pt}recs%
\isanewline%
}%
\SNIP{Hybrids-Paper-Statements:thm:rkr-not-recs+1-1}{%
\isa{\isaconst{sri{\isacharunderscore}{\kern0pt}sound}\ \isavar{slt}\ \isavar{sR}\ \isavar{E}\ \isavar{ar}\ \isavar{lv}\ \isavar{ante}\ \isavar{X}\ {\isasymLongrightarrow}\ {\isasymnot}\ \isaconst{recs}\ {\isacharbraceleft}{\kern0pt}\isabound{k}{\isachardot}{\kern0pt}\ \isaconst{prf{\isacharunderscore}{\kern0pt}derives{\isachardot}{\kern0pt}entails}\ {\isacharparenleft}{\kern0pt}\isaconst{sri{\isacharunderscore}{\kern0pt}host{\isachardot}{\kern0pt}sri{\isacharunderscore}{\kern0pt}derives}\ \isavar{E}\ \isavar{ar}\ \isavar{ante}\ \isavar{X}\ {\isacharparenleft}{\kern0pt}{\isasymlambda}{\isacharunderscore}{\kern0pt}\ {\isacharunderscore}{\kern0pt}{\isachardot}{\kern0pt}\ {\isacharbrackleft}{\kern0pt}{\isacharbrackright}{\kern0pt}{\isacharparenright}{\kern0pt}{\isacharparenright}{\kern0pt}\ {\isasymemptyset}\ {\isacharparenleft}{\kern0pt}\isaconst{decode}\ \isabound{k}{\isacharparenright}{\kern0pt}{\isacharbraceright}{\kern0pt}}%
}%
\SNIP{Hybrids-Paper-Statements:thm:rkr-rosser-not-recs+1-0}{%
\isakeywordONE{thm}\isamarkupfalse%
\ rkr{\isacharunderscore}{\kern0pt}rosser{\isacharunderscore}{\kern0pt}not{\isacharunderscore}{\kern0pt}recs%
\isanewline%
}%
\SNIP{Hybrids-Paper-Statements:thm:rkr-rosser-not-recs+1-1}{%
\isa{\isaconst{sri{\isacharunderscore}{\kern0pt}sound}\ \isavar{slt}\ \isavar{sR}\ \isavar{E}\ \isavar{ar}\ \isavar{lv}\ \isavar{ante}\ \isavar{X}\ {\isasymLongrightarrow}\ {\isasymnot}\ \isaconst{recs}\ {\isacharbraceleft}{\kern0pt}{\isasymlbrace}\isabound{c}{\isasymrbrace}\ {\isacharbar}{\kern0pt}\isabound{c}{\isachardot}{\kern0pt}\ \isaconst{prf{\isacharunderscore}{\kern0pt}derives{\isachardot}{\kern0pt}entails}\ {\isacharparenleft}{\kern0pt}\isaconst{sri{\isacharunderscore}{\kern0pt}host{\isachardot}{\kern0pt}sri{\isacharunderscore}{\kern0pt}derives}\ \isavar{E}\ \isavar{ar}\ \isavar{ante}\ \isavar{X}\ {\isacharparenleft}{\kern0pt}{\isasymlambda}{\isacharunderscore}{\kern0pt}\ {\isacharunderscore}{\kern0pt}{\isachardot}{\kern0pt}\ {\isacharbrackleft}{\kern0pt}{\isacharbrackright}{\kern0pt}{\isacharparenright}{\kern0pt}{\isacharparenright}{\kern0pt}\ {\isasymemptyset}\ \isabound{c}{\isacharbraceright}{\kern0pt}}%
}%
\SNIP{Hybrids-Paper-Statements:context:rga-syntax+3-0}{%
\isakeywordONE{context}\isamarkupfalse%
\ rga{\isacharunderscore}{\kern0pt}syntax%
}%
\SNIP{Hybrids-Paper-Statements:thm:sri-cert-iface-def+1-0}{%
\isakeywordONE{thm}\isamarkupfalse%
\ sri{\isacharunderscore}{\kern0pt}cert{\isacharunderscore}{\kern0pt}iface{\isacharunderscore}{\kern0pt}def%
\isanewline%
}%
\SNIP{Hybrids-Paper-Statements:thm:sri-cert-iface-def+1-1}{%
\isa{\isaconst{sri{\isacharunderscore}{\kern0pt}cert{\isacharunderscore}{\kern0pt}iface}\ \isavar{E}\ \isavar{Tr}\ \isavar{Fa}\ {\isacharequal}{\kern0pt}\ {\isacharparenleft}{\kern0pt}{\isacharparenleft}{\kern0pt}{\isasymforall}\isabound{w}{\isachardot}{\kern0pt}\ \isavar{Tr}\ {\isacharparenleft}{\kern0pt}\isactrlbold A\ \isactrlbold {\isasymcdot}\ \isabound{w}{\isacharparenright}{\kern0pt}\ {\isasymlongrightarrow}\ \isavar{E}\ {\isacharbraceleft}{\kern0pt}{\isacharbar}{\kern0pt}\isactrlbold v\isactrlsub {\isadigit{0}}\ \isactrlbold N{\isacharbar}{\kern0pt}{\isacharbraceright}{\kern0pt}\ {\isacharparenleft}{\kern0pt}{\isacharparenleft}{\kern0pt}{\isasymupharpoonleft}\isabound{w}{\isacharparenright}{\kern0pt}\ \isactrlbold {\isasymcdot}\ \isactrlbold v\isactrlsub {\isadigit{0}}{\isacharparenright}{\kern0pt}{\isacharparenright}{\kern0pt}\ {\isasymand}\ {\isacharparenleft}{\kern0pt}{\isasymforall}\isabound{w}{\isachardot}{\kern0pt}\ \isavar{Fa}\ {\isacharparenleft}{\kern0pt}\isactrlbold A\ \isactrlbold {\isasymcdot}\ \isabound{w}{\isacharparenright}{\kern0pt}\ {\isasymlongrightarrow}\ {\isacharparenleft}{\kern0pt}{\isasymexists}\isabound{n}{\isachardot}{\kern0pt}\ \isavar{Fa}\ {\isacharparenleft}{\kern0pt}\isabound{w}\ \isactrlbold {\isasymcdot}\ {\isacharparenleft}{\kern0pt}\isactrlbold n\isabound{n}{\isacharparenright}{\kern0pt}{\isacharparenright}{\kern0pt}{\isacharparenright}{\kern0pt}{\isacharparenright}{\kern0pt}\ {\isasymand}\ {\isacharparenleft}{\kern0pt}{\isasymforall}\isabound{a}\ \isabound{b}{\isachardot}{\kern0pt}\ \isavar{Tr}\ {\isacharparenleft}{\kern0pt}\isabound{a}\ \isactrlbold {\isasymor}\ \isabound{b}{\isacharparenright}{\kern0pt}\ {\isasymlongrightarrow}\ \isavar{Tr}\ \isabound{a}\ {\isasymor}\ \isavar{Tr}\ \isabound{b}{\isacharparenright}{\kern0pt}\ {\isasymand}\ {\isacharparenleft}{\kern0pt}{\isasymforall}\isabound{a}{\isachardot}{\kern0pt}\ \isavar{Tr}\ {\isacharparenleft}{\kern0pt}\isactrlbold {\isasymnot}\isabound{a}{\isacharparenright}{\kern0pt}\ {\isasymlongrightarrow}\ \isavar{Fa}\ \isabound{a}{\isacharparenright}{\kern0pt}\ {\isasymand}\ {\isacharparenleft}{\kern0pt}{\isasymforall}\isabound{t}{\isachardot}{\kern0pt}\ \isavar{Fa}\ \isabound{t}\ {\isasymlongrightarrow}\ {\isasymnot}\ \isavar{Tr}\ \isabound{t}{\isacharparenright}{\kern0pt}\ {\isasymand}\ {\isacharparenleft}{\kern0pt}{\isasymforall}\isabound{c}{\isachardot}{\kern0pt}\ \isaconst{prf{\isacharunderscore}{\kern0pt}derives{\isachardot}{\kern0pt}entails}\ \isaconst{rga{\isachardot}{\kern0pt}derives}\ {\isasymemptyset}\ \isabound{c}\ {\isasymlongrightarrow}\ \isavar{Tr}\ \isabound{c}{\isacharparenright}{\kern0pt}{\isacharparenright}{\kern0pt}}%
}%
\SNIP{Hybrids-Paper-Statements:context:sri-tab-re+1-0}{%
\isakeywordONE{context}\isamarkupfalse%
\ sri{\isacharunderscore}{\kern0pt}tab{\isacharunderscore}{\kern0pt}re%
}%
\SNIP{Hybrids-Paper-Statements:thm:n2pr-rkr-der+1-0}{%
\isakeywordONE{thm}\isamarkupfalse%
\ n{\isadigit{2}}pr{\isacharunderscore}{\kern0pt}rkr{\isacharunderscore}{\kern0pt}der%
\isanewline%
}%
\SNIP{Hybrids-Paper-Statements:thm:n2pr-rkr-der+1-1}{%
\isa{\isaconst{sri{\isacharunderscore}{\kern0pt}tab{\isacharunderscore}{\kern0pt}re}\ \isavar{slt}\ \isavar{sR}\ \isavar{E}\ \isavar{ar}\ \isavar{lv}\ \isavar{ante}\ \isavar{arC}\ \isavar{anteC}\ {\isasymLongrightarrow}\ \isaconst{n{\isadigit{2}}pr}\ {\isacharparenleft}{\kern0pt}{\isasymlambda}\isabound{x}\ \isabound{y}{\isachardot}{\kern0pt}\ {\isasymlbrace}\isaconst{try{\isacharunderscore}{\kern0pt}rule}\ {\isacharparenleft}{\kern0pt}\isaconst{sri{\isacharunderscore}{\kern0pt}host{\isachardot}{\kern0pt}sri{\isacharunderscore}{\kern0pt}derives}\ \isavar{E}\ \isavar{ar}\ \isavar{ante}\ \isaconst{sri{\isacharunderscore}{\kern0pt}noX}\ {\isacharparenleft}{\kern0pt}{\isasymlambda}{\isacharunderscore}{\kern0pt}\ {\isacharunderscore}{\kern0pt}{\isachardot}{\kern0pt}\ {\isacharbrackleft}{\kern0pt}{\isacharbrackright}{\kern0pt}{\isacharparenright}{\kern0pt}{\isacharparenright}{\kern0pt}\ \isabound{x}\ \isabound{y}{\isasymrbrace}{\isacharparenright}{\kern0pt}}%
}%
\SNIP{Hybrids-Paper-Statements:thm:rkr-entails-re+1-0}{%
\isakeywordONE{thm}\isamarkupfalse%
\ rkr{\isacharunderscore}{\kern0pt}entails{\isacharunderscore}{\kern0pt}re%
\isanewline%
}%
\SNIP{Hybrids-Paper-Statements:thm:rkr-entails-re+1-1}{%
\isa{\isaconst{sri{\isacharunderscore}{\kern0pt}tab{\isacharunderscore}{\kern0pt}re}\ \isavar{slt}\ \isavar{sR}\ \isavar{E}\ \isavar{ar}\ \isavar{lv}\ \isavar{ante}\ \isavar{arC}\ \isavar{anteC}\ {\isasymLongrightarrow}\ \isaconst{renp}\ {\isacharparenleft}{\kern0pt}{\isasymlambda}\isabound{z}{\isachardot}{\kern0pt}\ \isaconst{prf{\isacharunderscore}{\kern0pt}derives{\isachardot}{\kern0pt}entails}\ {\isacharparenleft}{\kern0pt}\isaconst{sri{\isacharunderscore}{\kern0pt}host{\isachardot}{\kern0pt}sri{\isacharunderscore}{\kern0pt}derives}\ \isavar{E}\ \isavar{ar}\ \isavar{ante}\ \isaconst{sri{\isacharunderscore}{\kern0pt}noX}\ {\isacharparenleft}{\kern0pt}{\isasymlambda}{\isacharunderscore}{\kern0pt}\ {\isacharunderscore}{\kern0pt}{\isachardot}{\kern0pt}\ {\isacharbrackleft}{\kern0pt}{\isacharbrackright}{\kern0pt}{\isacharparenright}{\kern0pt}{\isacharparenright}{\kern0pt}\ {\isacharparenleft}{\kern0pt}\isaconst{decode}\ {\isacharparenleft}{\kern0pt}\isaconst{cpx}\ \isabound{z}{\isacharparenright}{\kern0pt}{\isacharparenright}{\kern0pt}\ {\isacharparenleft}{\kern0pt}\isaconst{decode}\ {\isacharparenleft}{\kern0pt}\isaconst{cpy}\ \isabound{z}{\isacharparenright}{\kern0pt}{\isacharparenright}{\kern0pt}{\isacharparenright}{\kern0pt}}%
}%
\SNIP{Hybrids-Paper-Statements:context:sri-tab-rev+1-0}{%
\isakeywordONE{context}\isamarkupfalse%
\ sri{\isacharunderscore}{\kern0pt}tab{\isacharunderscore}{\kern0pt}rev%
}%
\SNIP{Hybrids-Paper-Statements:thm:rkr-halting-undecided+1-0}{%
\isakeywordONE{thm}\isamarkupfalse%
\ rkr{\isacharunderscore}{\kern0pt}halting{\isacharunderscore}{\kern0pt}undecided%
\isanewline%
}%
\SNIP{Hybrids-Paper-Statements:thm:rkr-halting-undecided+1-1}{%
\isa{\isaconst{sri{\isacharunderscore}{\kern0pt}tab{\isacharunderscore}{\kern0pt}rev}\ \isavar{slt}\ \isavar{sR}\ \isavar{E}\ \isavar{ar}\ \isavar{lv}\ \isavar{ante}\ \isavar{arC}\ \isavar{anteC}\ {\isasymLongrightarrow}\ {\isasymexists}\isabound{x}{\isachardot}{\kern0pt}\ \isabound{x}\ {\isasymin}\ {\isacharminus}{\kern0pt}\ \isaconst{diagK}\ {\isasymand}\ {\isasymnot}\ \isaconst{prf{\isacharunderscore}{\kern0pt}derives{\isachardot}{\kern0pt}entails}\ {\isacharparenleft}{\kern0pt}\isaconst{sri{\isacharunderscore}{\kern0pt}host{\isachardot}{\kern0pt}sri{\isacharunderscore}{\kern0pt}derives}\ \isavar{E}\ \isavar{ar}\ \isavar{ante}\ \isaconst{sri{\isacharunderscore}{\kern0pt}noX}\ {\isacharparenleft}{\kern0pt}{\isasymlambda}{\isacharunderscore}{\kern0pt}\ {\isacharunderscore}{\kern0pt}{\isachardot}{\kern0pt}\ {\isacharbrackleft}{\kern0pt}{\isacharbrackright}{\kern0pt}{\isacharparenright}{\kern0pt}{\isacharparenright}{\kern0pt}\ {\isasymemptyset}\ {\isacharparenleft}{\kern0pt}\isactrlbold A\ \isactrlbold {\isasymcdot}\ \isaconst{ofam}\ \isabound{x}{\isacharparenright}{\kern0pt}\ {\isasymand}\ {\isasymnot}\ \isaconst{prf{\isacharunderscore}{\kern0pt}derives{\isachardot}{\kern0pt}entails}\ {\isacharparenleft}{\kern0pt}\isaconst{sri{\isacharunderscore}{\kern0pt}host{\isachardot}{\kern0pt}sri{\isacharunderscore}{\kern0pt}derives}\ \isavar{E}\ \isavar{ar}\ \isavar{ante}\ \isaconst{sri{\isacharunderscore}{\kern0pt}noX}\ {\isacharparenleft}{\kern0pt}{\isasymlambda}{\isacharunderscore}{\kern0pt}\ {\isacharunderscore}{\kern0pt}{\isachardot}{\kern0pt}\ {\isacharbrackleft}{\kern0pt}{\isacharbrackright}{\kern0pt}{\isacharparenright}{\kern0pt}{\isacharparenright}{\kern0pt}\ {\isasymemptyset}\ {\isacharparenleft}{\kern0pt}\isactrlbold {\isasymnot}\isactrlbold A\ \isactrlbold {\isasymcdot}\ \isaconst{ofam}\ \isabound{x}{\isacharparenright}{\kern0pt}}%
}%
\SNIP{Hybrids-Paper-Statements:thm:rkr-no-biv+1-0}{%
\isakeywordONE{thm}\isamarkupfalse%
\ rkr{\isacharunderscore}{\kern0pt}no{\isacharunderscore}{\kern0pt}biv%
\isanewline%
}%
\SNIP{Hybrids-Paper-Statements:thm:rkr-no-biv+1-1}{%
\isa{\isaconst{sri{\isacharunderscore}{\kern0pt}tab{\isacharunderscore}{\kern0pt}rev}\ \isavar{slt}\ \isavar{sR}\ \isavar{E}\ \isavar{ar}\ \isavar{lv}\ \isavar{ante}\ \isavar{arC}\ \isavar{anteC}\ {\isasymLongrightarrow}\ {\isasymexists}\isabound{x}{\isachardot}{\kern0pt}\ \isabound{x}\ {\isasymin}\ {\isacharminus}{\kern0pt}\ \isaconst{diagK}\ {\isasymand}\ {\isasymnot}\ \isaconst{prf{\isacharunderscore}{\kern0pt}derives{\isachardot}{\kern0pt}entails}\ {\isacharparenleft}{\kern0pt}\isaconst{sri{\isacharunderscore}{\kern0pt}host{\isachardot}{\kern0pt}sri{\isacharunderscore}{\kern0pt}derives}\ \isavar{E}\ \isavar{ar}\ \isavar{ante}\ \isaconst{sri{\isacharunderscore}{\kern0pt}noX}\ {\isacharparenleft}{\kern0pt}{\isasymlambda}{\isacharunderscore}{\kern0pt}\ {\isacharunderscore}{\kern0pt}{\isachardot}{\kern0pt}\ {\isacharbrackleft}{\kern0pt}{\isacharbrackright}{\kern0pt}{\isacharparenright}{\kern0pt}{\isacharparenright}{\kern0pt}\ {\isasymemptyset}\ {\isacharparenleft}{\kern0pt}\isactrlbold A\ \isactrlbold {\isasymcdot}\ \isaconst{ofam}\ \isabound{x}\ \isactrlbold B{\isacharparenright}{\kern0pt}}%
}%
\SNIP{Hybrids-Paper-Statements:thm:rkr-ati-not-admissible+1-0}{%
\isakeywordONE{thm}\isamarkupfalse%
\ rkr{\isacharunderscore}{\kern0pt}ati{\isacharunderscore}{\kern0pt}not{\isacharunderscore}{\kern0pt}admissible%
\isanewline%
}%
\SNIP{Hybrids-Paper-Statements:thm:rkr-ati-not-admissible+1-1}{%
\isa{\isaconst{sri{\isacharunderscore}{\kern0pt}tab{\isacharunderscore}{\kern0pt}rev}\ \isavar{slt}\ \isavar{sR}\ \isavar{E}\ \isavar{ar}\ \isavar{lv}\ \isavar{ante}\ \isavar{arC}\ \isavar{anteC}\ {\isasymLongrightarrow}\ {\isasymnot}\ {\isacharparenleft}{\kern0pt}{\isasymforall}\isabound{{\isasymGamma}}\ \isabound{u}{\isachardot}{\kern0pt}\ \isaconst{prf{\isacharunderscore}{\kern0pt}derives{\isachardot}{\kern0pt}entails}\ {\isacharparenleft}{\kern0pt}\isaconst{sri{\isacharunderscore}{\kern0pt}host{\isachardot}{\kern0pt}sri{\isacharunderscore}{\kern0pt}derives}\ \isavar{E}\ \isavar{ar}\ \isavar{ante}\ \isaconst{sri{\isacharunderscore}{\kern0pt}noX}\ {\isacharparenleft}{\kern0pt}{\isasymlambda}{\isacharunderscore}{\kern0pt}\ {\isacharunderscore}{\kern0pt}{\isachardot}{\kern0pt}\ {\isacharbrackleft}{\kern0pt}{\isacharbrackright}{\kern0pt}{\isacharparenright}{\kern0pt}{\isacharparenright}{\kern0pt}\ \isabound{{\isasymGamma}}\ {\isacharparenleft}{\kern0pt}\isactrlbold A\ \isactrlbold {\isasymcdot}\ {\isacharparenleft}{\kern0pt}\isactrlbold {\isasymlambda}{\isacharparenleft}{\kern0pt}{\isacharparenleft}{\kern0pt}{\isasymupharpoonleft}\isabound{u}{\isacharparenright}{\kern0pt}\ \isactrlbold {\isasymcdot}\ \isactrlbold v\isactrlsub {\isadigit{0}}\ \isactrlbold B{\isacharparenright}{\kern0pt}{\isacharparenright}{\kern0pt}{\isacharparenright}{\kern0pt}\ {\isasymlongrightarrow}\ \isaconst{prf{\isacharunderscore}{\kern0pt}derives{\isachardot}{\kern0pt}entails}\ {\isacharparenleft}{\kern0pt}\isaconst{sri{\isacharunderscore}{\kern0pt}host{\isachardot}{\kern0pt}sri{\isacharunderscore}{\kern0pt}derives}\ \isavar{E}\ \isavar{ar}\ \isavar{ante}\ \isaconst{sri{\isacharunderscore}{\kern0pt}noX}\ {\isacharparenleft}{\kern0pt}{\isasymlambda}{\isacharunderscore}{\kern0pt}\ {\isacharunderscore}{\kern0pt}{\isachardot}{\kern0pt}\ {\isacharbrackleft}{\kern0pt}{\isacharbrackright}{\kern0pt}{\isacharparenright}{\kern0pt}{\isacharparenright}{\kern0pt}\ \isabound{{\isasymGamma}}\ {\isacharparenleft}{\kern0pt}\isactrlbold A\ \isactrlbold {\isasymcdot}\ \isabound{u}\ \isactrlbold B{\isacharparenright}{\kern0pt}{\isacharparenright}{\kern0pt}}%
}%
\SNIP{Hybrids-Paper-Statements:context:oga+3-0}{%
\isakeywordONE{context}\isamarkupfalse%
\ oga%
}%
\SNIP{Hybrids-Paper-Statements:thm:grk-vs-oga+1-0}{%
\isakeywordONE{thm}\isamarkupfalse%
\ grk{\isacharunderscore}{\kern0pt}vs{\isacharunderscore}{\kern0pt}oga%
\isanewline%
}%
\SNIP{Hybrids-Paper-Statements:thm:grk-vs-oga+1-1}{%
\isa{{\isasymexists}\isabound{x}{\isachardot}{\kern0pt}\ \isabound{x}\ {\isasymin}\ {\isacharminus}{\kern0pt}\ \isaconst{diagK}\ {\isasymand}\ {\isasymnot}\ \isaconst{grk{\isacharunderscore}{\kern0pt}ent}\ {\isacharbraceleft}{\kern0pt}{\isacharbar}{\kern0pt}{\isacharbar}{\kern0pt}{\isacharbraceright}{\kern0pt}\ {\isacharparenleft}{\kern0pt}\isactrlbold A\ \isactrlbold {\isasymcdot}\ \isaconst{rga{\isachardot}{\kern0pt}ofam}\ \isabound{x}\ \isactrlbold B{\isacharparenright}{\kern0pt}\ {\isasymand}\ {\isasymemptyset}\ {\isasymturnstile}\ \isactrlbold A\ \isactrlbold {\isasymcdot}\ \isaconst{rga{\isachardot}{\kern0pt}ofam}\ \isabound{x}\ \isactrlbold B}%
}%
\SNIP{Hybrids-Paper-Statements:context:gcalc-ati+1-0}{%
\isakeywordONE{context}\isamarkupfalse%
\ gcalc{\isacharunderscore}{\kern0pt}ati%
}%
\SNIP{Hybrids-Paper-Statements:thm:grk-vs-ati+1-0}{%
\isakeywordONE{thm}\isamarkupfalse%
\ grk{\isacharunderscore}{\kern0pt}vs{\isacharunderscore}{\kern0pt}ati%
\isanewline%
}%
\SNIP{Hybrids-Paper-Statements:thm:grk-vs-ati+1-1}{%
\isa{\isaconst{gcalc{\isacharunderscore}{\kern0pt}ati}\ \isavar{ent}\ {\isasymLongrightarrow}\ {\isasymexists}\isabound{x}{\isachardot}{\kern0pt}\ \isabound{x}\ {\isasymin}\ {\isacharminus}{\kern0pt}\ \isaconst{diagK}\ {\isasymand}\ {\isasymnot}\ \isaconst{grk{\isacharunderscore}{\kern0pt}ent}\ {\isacharbraceleft}{\kern0pt}{\isacharbar}{\kern0pt}{\isacharbar}{\kern0pt}{\isacharbraceright}{\kern0pt}\ {\isacharparenleft}{\kern0pt}\isactrlbold A\ \isactrlbold {\isasymcdot}\ \isaconst{rga{\isachardot}{\kern0pt}ofam}\ \isabound{x}\ \isactrlbold B{\isacharparenright}{\kern0pt}\ {\isasymand}\ \isavar{ent}\ {\isasymemptyset}\ {\isacharparenleft}{\kern0pt}\isactrlbold A\ \isactrlbold {\isasymcdot}\ \isaconst{rga{\isachardot}{\kern0pt}ofam}\ \isabound{x}\ \isactrlbold B{\isacharparenright}{\kern0pt}}%
}%
\SNIP{Hybrids-Paper-Statements:context:sri-hostv+1-0}{%
\isakeywordONE{context}\isamarkupfalse%
\ sri{\isacharunderscore}{\kern0pt}hostv%
}%
\SNIP{Hybrids-Paper-Statements:thm:sri-L-iff-top+1-0}{%
\isakeywordONE{thm}\isamarkupfalse%
\ sri{\isacharunderscore}{\kern0pt}L{\isacharunderscore}{\kern0pt}iff{\isacharunderscore}{\kern0pt}top%
\isanewline%
}%
\SNIP{Hybrids-Paper-Statements:thm:sri-L-iff-top+1-1}{%
\isa{{\isasymlbrakk}\isaconst{sri{\isacharunderscore}{\kern0pt}hostv}\ \isavar{slt}\ \isavar{sR}\ \isavar{E}\ \isavar{ar}\ \isavar{lv}\ \isavar{ante}\ \isavar{X}{\isacharsemicolon}{\kern0pt}\ \isavar{k}\ {\isasymin}\ \isavar{E}{\isacharsemicolon}{\kern0pt}\ \isaconst{length}\ \isavar{ns}\ {\isacharequal}{\kern0pt}\ \isavar{ar}\ \isavar{k}{\isasymrbrakk}\ {\isasymLongrightarrow}\ \isaconst{sri{\isacharunderscore}{\kern0pt}host{\isachardot}{\kern0pt}sri{\isacharunderscore}{\kern0pt}L}\ \isavar{slt}\ \isavar{E}\ \isavar{ar}\ \isavar{lv}\ \isavar{ante}\ \isavar{X}\ \isavar{bnd}\ {\isacharparenleft}{\kern0pt}\isavar{lv}\ \isavar{k}{\isacharparenright}{\kern0pt}\ {\isacharparenleft}{\kern0pt}\isavar{ante}\ \isavar{k}\ {\isacharparenleft}{\kern0pt}\isaconst{map}\ \isaconst{trm{\isacharunderscore}{\kern0pt}num}\ \isavar{ns}{\isacharparenright}{\kern0pt}{\isacharparenright}{\kern0pt}\ {\isacharequal}{\kern0pt}\ {\isacharparenleft}{\kern0pt}{\isasymexists}\isabound{s}{\isachardot}{\kern0pt}\ \isaconst{sri{\isacharunderscore}{\kern0pt}host{\isachardot}{\kern0pt}rko}\ \isavar{E}\ \isavar{ar}\ \isavar{lv}\ \isavar{ante}\ \isavar{X}\ \isavar{bnd}\ {\isacharparenleft}{\kern0pt}\isaconst{sri{\isacharunderscore}{\kern0pt}host{\isachardot}{\kern0pt}sri{\isacharunderscore}{\kern0pt}L}\ \isavar{slt}\ \isavar{E}\ \isavar{ar}\ \isavar{lv}\ \isavar{ante}\ \isavar{X}\ \isavar{bnd}{\isacharparenright}{\kern0pt}\ {\isacharparenleft}{\kern0pt}{\isasymlambda}{\isacharunderscore}{\kern0pt}{\isachardot}{\kern0pt}\ \isaconst{True}{\isacharparenright}{\kern0pt}\ \isabound{s}\ {\isacharparenleft}{\kern0pt}\isavar{ante}\ \isavar{k}\ {\isacharparenleft}{\kern0pt}\isaconst{map}\ \isaconst{trm{\isacharunderscore}{\kern0pt}num}\ \isavar{ns}{\isacharparenright}{\kern0pt}{\isacharparenright}{\kern0pt}\ {\isasymlbrace}\isaconst{True}{\isasymrbrace}{\isacharparenright}{\kern0pt}}%
}%
\SNIP{Hybrids-Paper-Statements:thm:sri-R-val-host+1-0}{%
\isakeywordONE{thm}\isamarkupfalse%
\ sri{\isacharunderscore}{\kern0pt}R{\isacharunderscore}{\kern0pt}val{\isacharunderscore}{\kern0pt}host%
\isanewline%
}%
\SNIP{Hybrids-Paper-Statements:thm:sri-R-val-host+1-1}{%
\isa{\isaconst{sri{\isacharunderscore}{\kern0pt}hostv}\ \isavar{slt}\ \isavar{sR}\ \isavar{E}\ \isavar{ar}\ \isavar{lv}\ \isavar{ante}\ \isavar{X}\ {\isasymLongrightarrow}\ {\isasymexists}\isabound{s}{\isachardot}{\kern0pt}\ \isaconst{sri{\isacharunderscore}{\kern0pt}host{\isachardot}{\kern0pt}rko}\ \isavar{E}\ \isavar{ar}\ \isavar{lv}\ \isavar{ante}\ \isavar{X}\ \isavar{bnd}\ \isavar{L}\ \isavar{Kp}\ \isabound{s}\ {\isacharparenleft}{\kern0pt}\isavar{sR}\ \isavar{r}\ \isactrlbold {\isasymcdot}\ {\isacharparenleft}{\kern0pt}\isactrlbold n\isavar{a}{\isacharparenright}{\kern0pt}\ \isactrlbold {\isasymcdot}\ {\isacharparenleft}{\kern0pt}\isactrlbold n\isavar{b}{\isacharparenright}{\kern0pt}{\isacharparenright}{\kern0pt}\ {\isasymlbrace}\isavar{slt}\ \isavar{r}\ \isavar{a}\ \isavar{b}{\isasymrbrace}}%
}%
\SNIP{Hybrids-Paper-Statements:thm:sri-acc-conj+1-0}{%
\isakeywordONE{thm}\isamarkupfalse%
\ sri{\isacharunderscore}{\kern0pt}acc{\isacharunderscore}{\kern0pt}conj%
\isanewline%
}%
\SNIP{Hybrids-Paper-Statements:thm:sri-acc-conj+1-1}{%
\isa{{\isasymlbrakk}\isaconst{sri{\isacharunderscore}{\kern0pt}hostv}\ \isavar{slt}\ \isavar{sR}\ \isavar{E}\ \isavar{ar}\ \isavar{lv}\ \isavar{ante}\ \isavar{X}{\isacharsemicolon}{\kern0pt}\ \isaconst{sri{\isacharunderscore}{\kern0pt}host{\isachardot}{\kern0pt}rko}\ \isavar{E}\ \isavar{ar}\ \isavar{lv}\ \isavar{ante}\ \isavar{X}\ \isavar{bnd}\ \isavar{L}\ \isavar{Kp}\ \isavar{s}\ {\isacharparenleft}{\kern0pt}\isaconst{sri{\isacharunderscore}{\kern0pt}acc}\ {\isacharparenleft}{\kern0pt}\isavar{sR}\ \isavar{r}{\isacharparenright}{\kern0pt}\ \isactrlbold {\isasymcdot}\ {\isacharparenleft}{\kern0pt}\isactrlbold n\isavar{b}{\isacharparenright}{\kern0pt}\ \isactrlbold {\isasymand}\ \isavar{{\isasympsi}}{\isacharparenright}{\kern0pt}\ {\isasymlbrace}\isaconst{True}{\isasymrbrace}{\isasymrbrakk}\ {\isasymLongrightarrow}\ \isavar{b}\ {\isasymin}\ \isaconst{sri{\isacharunderscore}{\kern0pt}ord{\isachardot}{\kern0pt}sri{\isacharunderscore}{\kern0pt}accs}\ \isavar{slt}\ \isavar{r}}%
}%
\SNIP{Hybrids-Paper-Statements:thm:sri-lvl-down+1-0}{%
\isakeywordONE{thm}\isamarkupfalse%
\ sri{\isacharunderscore}{\kern0pt}lvl{\isacharunderscore}{\kern0pt}down%
\isanewline%
}%
\SNIP{Hybrids-Paper-Statements:thm:sri-lvl-down+1-1}{%
\isa{{\isasymlbrakk}\isaconst{sri{\isacharunderscore}{\kern0pt}hostv}\ \isavar{slt}\ \isavar{sR}\ \isavar{E}\ \isavar{ar}\ \isavar{lv}\ \isavar{ante}\ \isavar{X}{\isacharsemicolon}{\kern0pt}\ \isavar{k}\ {\isasymin}\ \isavar{E}{\isacharsemicolon}{\kern0pt}\ \isaconst{length}\ \isavar{ns}\ {\isacharequal}{\kern0pt}\ \isavar{ar}\ \isavar{k}{\isacharsemicolon}{\kern0pt}\ \isaconst{sri{\isacharunderscore}{\kern0pt}host{\isachardot}{\kern0pt}rko}\ \isavar{E}\ \isavar{ar}\ \isavar{lv}\ \isavar{ante}\ \isavar{X}\ \isavar{bnd}\ {\isacharparenleft}{\kern0pt}\isaconst{sri{\isacharunderscore}{\kern0pt}host{\isachardot}{\kern0pt}sri{\isacharunderscore}{\kern0pt}L}\ \isavar{slt}\ \isavar{E}\ \isavar{ar}\ \isavar{lv}\ \isavar{ante}\ \isavar{X}\ \isavar{bnd}{\isacharparenright}{\kern0pt}\ {\isacharparenleft}{\kern0pt}{\isasymlambda}{\isacharunderscore}{\kern0pt}{\isachardot}{\kern0pt}\ \isaconst{True}{\isacharparenright}{\kern0pt}\ \isavar{s}\ {\isacharparenleft}{\kern0pt}\isavar{ante}\ \isavar{k}\ {\isacharparenleft}{\kern0pt}\isaconst{map}\ \isaconst{trm{\isacharunderscore}{\kern0pt}num}\ \isavar{ns}{\isacharparenright}{\kern0pt}{\isacharparenright}{\kern0pt}\ {\isasymlbrace}\isaconst{True}{\isasymrbrace}{\isasymrbrakk}\ {\isasymLongrightarrow}\ \isaconst{sri{\isacharunderscore}{\kern0pt}host{\isachardot}{\kern0pt}sri{\isacharunderscore}{\kern0pt}L}\ \isavar{slt}\ \isavar{E}\ \isavar{ar}\ \isavar{lv}\ \isavar{ante}\ \isavar{X}\ \isavar{bnd}\ {\isacharparenleft}{\kern0pt}\isavar{lv}\ \isavar{k}{\isacharparenright}{\kern0pt}\ {\isacharparenleft}{\kern0pt}\isavar{ante}\ \isavar{k}\ {\isacharparenleft}{\kern0pt}\isaconst{map}\ \isaconst{trm{\isacharunderscore}{\kern0pt}num}\ \isavar{ns}{\isacharparenright}{\kern0pt}{\isacharparenright}{\kern0pt}}%
}%
\SNIP{Hybrids-Paper-Statements:context:sri-host-lv+1-0}{%
\isakeywordONE{context}\isamarkupfalse%
\ sri{\isacharunderscore}{\kern0pt}host{\isacharunderscore}{\kern0pt}lv%
}%
\SNIP{Hybrids-Paper-Statements:thm:sri-LO-agree+1-0}{%
\isakeywordONE{thm}\isamarkupfalse%
\ sri{\isacharunderscore}{\kern0pt}LO{\isacharunderscore}{\kern0pt}agree%
\isanewline%
}%
\SNIP{Hybrids-Paper-Statements:thm:sri-LO-agree+1-1}{%
\isa{{\isasymlbrakk}\isaconst{sri{\isacharunderscore}{\kern0pt}host{\isacharunderscore}{\kern0pt}lv}\ \isavar{slt}\ \isavar{sR}\ \isavar{E}\ \isavar{ar}\ \isavar{lv}\ \isavar{ante}\ \isavar{X}{\isacharsemicolon}{\kern0pt}\ \isavar{k}\ {\isasymin}\ \isavar{E}{\isacharsemicolon}{\kern0pt}\ \isaconst{length}\ \isavar{ns}\ {\isacharequal}{\kern0pt}\ \isavar{ar}\ \isavar{k}{\isasymrbrakk}\ {\isasymLongrightarrow}\ \isaconst{sri{\isacharunderscore}{\kern0pt}host{\isachardot}{\kern0pt}sri{\isacharunderscore}{\kern0pt}LO}\ \isavar{E}\ \isavar{ar}\ \isavar{lv}\ \isavar{ante}\ \isavar{X}\ \isavar{bnd}\ {\isacharparenleft}{\kern0pt}\isavar{lv}\ \isavar{k}{\isacharparenright}{\kern0pt}\ {\isacharparenleft}{\kern0pt}\isavar{ante}\ \isavar{k}\ {\isacharparenleft}{\kern0pt}\isaconst{map}\ \isaconst{trm{\isacharunderscore}{\kern0pt}num}\ \isavar{ns}{\isacharparenright}{\kern0pt}{\isacharparenright}{\kern0pt}\ {\isacharequal}{\kern0pt}\ \isaconst{sri{\isacharunderscore}{\kern0pt}host{\isachardot}{\kern0pt}sri{\isacharunderscore}{\kern0pt}L}\ \isavar{slt}\ \isavar{E}\ \isavar{ar}\ \isavar{lv}\ \isavar{ante}\ \isavar{X}\ \isavar{bnd}\ {\isacharparenleft}{\kern0pt}\isavar{lv}\ \isavar{k}{\isacharparenright}{\kern0pt}\ {\isacharparenleft}{\kern0pt}\isavar{ante}\ \isavar{k}\ {\isacharparenleft}{\kern0pt}\isaconst{map}\ \isaconst{trm{\isacharunderscore}{\kern0pt}num}\ \isavar{ns}{\isacharparenright}{\kern0pt}{\isacharparenright}{\kern0pt}}%
}%
\SNIP{Hybrids-Paper-Statements:thm:sri-LO-top+1-0}{%
\isakeywordONE{thm}\isamarkupfalse%
\ sri{\isacharunderscore}{\kern0pt}LO{\isacharunderscore}{\kern0pt}top%
\isanewline%
}%
\SNIP{Hybrids-Paper-Statements:thm:sri-LO-top+1-1}{%
\isa{\isaconst{sri{\isacharunderscore}{\kern0pt}host{\isacharunderscore}{\kern0pt}lv}\ \isavar{slt}\ \isavar{sR}\ \isavar{E}\ \isavar{ar}\ \isavar{lv}\ \isavar{ante}\ \isavar{X}\ {\isasymLongrightarrow}\ \isaconst{sri{\isacharunderscore}{\kern0pt}host{\isachardot}{\kern0pt}rko}\ \isavar{E}\ \isavar{ar}\ \isavar{lv}\ \isavar{ante}\ \isavar{X}\ \isavar{bnd}\ {\isacharparenleft}{\kern0pt}\isaconst{sri{\isacharunderscore}{\kern0pt}host{\isachardot}{\kern0pt}sri{\isacharunderscore}{\kern0pt}LO}\ \isavar{E}\ \isavar{ar}\ \isavar{lv}\ \isavar{ante}\ \isavar{X}\ \isavar{bnd}{\isacharparenright}{\kern0pt}\ {\isacharparenleft}{\kern0pt}{\isasymlambda}{\isacharunderscore}{\kern0pt}{\isachardot}{\kern0pt}\ \isaconst{True}{\isacharparenright}{\kern0pt}\ {\isacharequal}{\kern0pt}\ \isaconst{sri{\isacharunderscore}{\kern0pt}host{\isachardot}{\kern0pt}rko}\ \isavar{E}\ \isavar{ar}\ \isavar{lv}\ \isavar{ante}\ \isavar{X}\ \isavar{bnd}\ {\isacharparenleft}{\kern0pt}\isaconst{sri{\isacharunderscore}{\kern0pt}host{\isachardot}{\kern0pt}sri{\isacharunderscore}{\kern0pt}L}\ \isavar{slt}\ \isavar{E}\ \isavar{ar}\ \isavar{lv}\ \isavar{ante}\ \isavar{X}\ \isavar{bnd}{\isacharparenright}{\kern0pt}\ {\isacharparenleft}{\kern0pt}{\isasymlambda}{\isacharunderscore}{\kern0pt}{\isachardot}{\kern0pt}\ \isaconst{True}{\isacharparenright}{\kern0pt}}%
}%
\SNIP{Hybrids-Paper-Statements:context:sri-ord+1-0}{%
\isakeywordONE{context}\isamarkupfalse%
\ sri{\isacharunderscore}{\kern0pt}ord%
}%
\SNIP{Hybrids-Paper-Statements:thm:sri-accs-def+1-0}{%
\isakeywordONE{thm}\isamarkupfalse%
\ sri{\isacharunderscore}{\kern0pt}accs{\isacharunderscore}{\kern0pt}def%
\isanewline%
}%
\SNIP{Hybrids-Paper-Statements:thm:sri-accs-def+1-1}{%
\isa{\isaconst{sri{\isacharunderscore}{\kern0pt}ord}\ \isavar{sR}\ {\isasymLongrightarrow}\ \isaconst{sri{\isacharunderscore}{\kern0pt}ord{\isachardot}{\kern0pt}sri{\isacharunderscore}{\kern0pt}accs}\ \isavar{slt}\ \isavar{r}\ {\isacharequal}{\kern0pt}\ \isaconst{Wellfounded{\isachardot}{\kern0pt}acc}\ {\isacharbraceleft}{\kern0pt}{\isacharparenleft}{\kern0pt}\isabound{x}{\isacharcomma}{\kern0pt}\ \isabound{y}{\isacharparenright}{\kern0pt}{\isachardot}{\kern0pt}\ \isavar{slt}\ \isavar{r}\ \isabound{x}\ \isabound{y}{\isacharbraceright}{\kern0pt}}%
}%
\SNIP{Hybrids-Paper-Statements:thm:sri-ltw-def+1-0}{%
\isakeywordONE{thm}\isamarkupfalse%
\ sri{\isacharunderscore}{\kern0pt}ltw{\isacharunderscore}{\kern0pt}def%
\isanewline%
}%
\SNIP{Hybrids-Paper-Statements:thm:sri-ltw-def+1-1}{%
\isa{\isaconst{sri{\isacharunderscore}{\kern0pt}ord}\ \isavar{sR}\ {\isasymLongrightarrow}\ \isaconst{sri{\isacharunderscore}{\kern0pt}ord{\isachardot}{\kern0pt}sri{\isacharunderscore}{\kern0pt}ltw}\ \isavar{slt}\ \isavar{r}\ {\isacharequal}{\kern0pt}\ {\isacharbraceleft}{\kern0pt}{\isacharparenleft}{\kern0pt}\isabound{a}{\isacharcomma}{\kern0pt}\ \isabound{b}{\isacharparenright}{\kern0pt}{\isachardot}{\kern0pt}\ \isavar{slt}\ \isavar{r}\ \isabound{a}\ \isabound{b}\ {\isasymand}\ \isabound{b}\ {\isasymin}\ \isaconst{sri{\isacharunderscore}{\kern0pt}ord{\isachardot}{\kern0pt}sri{\isacharunderscore}{\kern0pt}accs}\ \isavar{slt}\ \isavar{r}{\isacharbraceright}{\kern0pt}}%
}%
\SNIP{Hybrids-Paper-Statements:thm:sri-lex-def+1-0}{%
\isakeywordONE{thm}\isamarkupfalse%
\ sri{\isacharunderscore}{\kern0pt}lex{\isacharunderscore}{\kern0pt}def%
\isanewline%
}%
\SNIP{Hybrids-Paper-Statements:thm:sri-lex-def+1-1}{%
\isa{\isaconst{sri{\isacharunderscore}{\kern0pt}ord}\ \isavar{sR}\ {\isasymLongrightarrow}\ \isaconst{sri{\isacharunderscore}{\kern0pt}ord{\isachardot}{\kern0pt}sri{\isacharunderscore}{\kern0pt}lex}\ \isavar{slt}\ {\isacharequal}{\kern0pt}\ {\isacharbraceleft}{\kern0pt}{\isacharparenleft}{\kern0pt}{\isacharparenleft}{\kern0pt}\isabound{r{\isadigit{1}}}{\isacharcomma}{\kern0pt}\ \isabound{a}{\isacharparenright}{\kern0pt}{\isacharcomma}{\kern0pt}\ \isabound{r{\isadigit{2}}}{\isacharcomma}{\kern0pt}\ \isabound{b}{\isacharparenright}{\kern0pt}{\isachardot}{\kern0pt}\ \isabound{r{\isadigit{1}}}\ {\isacharless}{\kern0pt}\ \isabound{r{\isadigit{2}}}\ {\isasymor}\ \isabound{r{\isadigit{1}}}\ {\isacharequal}{\kern0pt}\ \isabound{r{\isadigit{2}}}\ {\isasymand}\ {\isacharparenleft}{\kern0pt}\isabound{a}{\isacharcomma}{\kern0pt}\ \isabound{b}{\isacharparenright}{\kern0pt}\ {\isasymin}\ \isaconst{sri{\isacharunderscore}{\kern0pt}ord{\isachardot}{\kern0pt}sri{\isacharunderscore}{\kern0pt}ltw}\ \isavar{slt}\ \isabound{r{\isadigit{1}}}{\isacharbraceright}{\kern0pt}}%
}%
\SNIP{Hybrids-Paper-Statements:thm:sri-lex-wf+1-0}{%
\isakeywordONE{thm}\isamarkupfalse%
\ sri{\isacharunderscore}{\kern0pt}lex{\isacharunderscore}{\kern0pt}wf%
\isanewline%
}%
\SNIP{Hybrids-Paper-Statements:thm:sri-lex-wf+1-1}{%
\isa{\isaconst{sri{\isacharunderscore}{\kern0pt}ord}\ \isavar{sR}\ {\isasymLongrightarrow}\ \isaconst{wf}\ {\isacharparenleft}{\kern0pt}\isaconst{sri{\isacharunderscore}{\kern0pt}ord{\isachardot}{\kern0pt}sri{\isacharunderscore}{\kern0pt}lex}\ \isavar{slt}{\isacharparenright}{\kern0pt}}%
}%
\SNIP{Hybrids-Paper-Statements:setup:8aee8f4e5871446c+1-0-0}{%
hps{\isacharunderscore}{\kern0pt}prefer\ {\isacharbrackleft}{\kern0pt}{\isachardoublequote}{\kern0pt}gma{\isacharunderscore}{\kern0pt}ex{\isacharunderscore}{\kern0pt}A{\isadigit{0}}{\isachardoublequote}{\kern0pt}{\isacharcomma}{\kern0pt}\ {\isachardoublequote}{\kern0pt}gpg{\isacharunderscore}{\kern0pt}ctl{\isacharunderscore}{\kern0pt}idf{\isachardoublequote}{\kern0pt}{\isacharcomma}{\kern0pt}\ {\isachardoublequote}{\kern0pt}gpg{\isacharunderscore}{\kern0pt}ctl{\isacharunderscore}{\kern0pt}PiNN{\isachardoublequote}{\kern0pt}{\isacharbrackright}{\kern0pt}%
}%
\SNIP{Hybrids-Paper-Statements:setup:8aee8f4e5871446c+1-0}{%
\isakeywordONE{setup}\isamarkupfalse%
\ {\Cartouche{Hybrids-Paper-Statements:setup:8aee8f4e5871446c+1}{0}{0}}%
\endisatagML
{\isafoldML}%
\isadelimML%
}%
\SNIP{Hybrids-Paper-Statements:context:gzf-evalA+1-0}{%
\isakeywordONE{context}\isamarkupfalse%
\ gzf{\isacharunderscore}{\kern0pt}evalA%
}%
\SNIP{Hybrids-Paper-Statements:thm:gtg-chain-1-iff+1-0}{%
\isakeywordONE{thm}\isamarkupfalse%
\ gtg{\isacharunderscore}{\kern0pt}chain{\isacharunderscore}{\kern0pt}{\isadigit{1}}{\isacharunderscore}{\kern0pt}iff%
\isanewline%
}%
\SNIP{Hybrids-Paper-Statements:thm:gtg-chain-1-iff+1-1}{%
\isa{\isaconst{gzf{\isacharunderscore}{\kern0pt}evalA}\ \isavar{mem}\ \isavar{memp}\ \isavar{mpair}\ \isavar{muni}\ \isavar{mpow}\ \isavar{mrep}\ \isavar{msep}\ \isavar{momg}\ \isavar{mch}\ \isavar{gzh}\ \isavar{gzv}\ {\isasymLongrightarrow}\ \isaconst{gtg{\isacharunderscore}{\kern0pt}chain}\ \isavar{mem}\ {\isacharparenleft}{\kern0pt}\isaconst{Suc}\ {\isadigit{0}}{\isacharparenright}{\kern0pt}\ {\isacharequal}{\kern0pt}\ {\isacharparenleft}{\kern0pt}{\isasymexists}\isabound{{\isasymeta}}{\isachardot}{\kern0pt}\ \isaconst{gzf{\isacharunderscore}{\kern0pt}frm{\isachardot}{\kern0pt}gml{\isacharunderscore}{\kern0pt}psat}\ \isavar{mem}\ \isabound{{\isasymeta}}\ \isaconst{gml{\isacharunderscore}{\kern0pt}uZ}\ \isaconst{True}{\isacharparenright}{\kern0pt}}%
}%
\SNIP{Hybrids-Paper-Statements:context:gtg-modelN+1-0}{%
\isakeywordONE{context}\isamarkupfalse%
\ gtg{\isacharunderscore}{\kern0pt}modelN%
}%
\SNIP{Hybrids-Paper-Statements:thm:gtg-sound+1-0}{%
\isakeywordONE{thm}\isamarkupfalse%
\ gtg{\isacharunderscore}{\kern0pt}sound%
\isanewline%
}%
\SNIP{Hybrids-Paper-Statements:thm:gtg-sound+1-1}{%
\isa{{\isasymlbrakk}\isaconst{gtg{\isacharunderscore}{\kern0pt}modelN}\ \isavar{mem}\ \isavar{memp}\ \isavar{mpair}\ \isavar{muni}\ \isavar{mpow}\ \isavar{mrep}\ \isavar{msep}\ \isavar{momg}\ \isavar{mch}\ \isavar{gzh}\ \isavar{gzv}\ \isavar{n}{\isacharsemicolon}{\kern0pt}\ \isaconst{gtg{\isacharunderscore}{\kern0pt}le}\ \isavar{lv}\ {\isacharparenleft}{\kern0pt}\isaconst{TwN}\ \isavar{n}{\isacharparenright}{\kern0pt}{\isasymrbrakk}\ {\isasymLongrightarrow}\ {\isasymnot}\ \isaconst{gtg{\isacharunderscore}{\kern0pt}ent}\ \isavar{gp}\ \isavar{lv}\ {\isacharbraceleft}{\kern0pt}{\isacharbar}{\kern0pt}{\isacharbar}{\kern0pt}{\isacharbraceright}{\kern0pt}\ {\isacharparenleft}{\kern0pt}\isactrlbold {\isadigit{0}}\ \isactrlbold {\isacharequal}{\kern0pt}\ \isactrlbold {\isadigit{1}}{\isacharparenright}{\kern0pt}}%
}%
\SNIP{Hybrids-Paper-Statements:context:gtg-pibCh+1-0}{%
\isakeywordONE{context}\isamarkupfalse%
\ gtg{\isacharunderscore}{\kern0pt}pibCh%
}%
\SNIP{Hybrids-Paper-Statements:thm:gtg-rel-ac+1-0}{%
\isakeywordONE{thm}\isamarkupfalse%
\ gtg{\isacharunderscore}{\kern0pt}rel{\isacharunderscore}{\kern0pt}ac%
\isanewline%
}%
\SNIP{Hybrids-Paper-Statements:thm:gtg-rel-ac+1-1}{%
\isa{{\isasymlbrakk}\isaconst{gtg{\isacharunderscore}{\kern0pt}pibCh}\ \isavar{sS}\ \isavar{sEq}\ \isavar{sMem}\ \isavar{sAll}\ \isavar{W}\ \isavar{HS}\ \isavar{ent}\ \isavar{sEmp}\ \isavar{sPair}\ \isavar{sUni}\ \isavar{sPow}\ \isavar{sSep}\ \isavar{sRep}\ \isavar{sCh}{\isacharsemicolon}{\kern0pt}\ \isaconst{wfcW}\ \isavar{W}\ \isavar{{\isasymDelta}}{\isacharsemicolon}{\kern0pt}\ {\isasymAnd}\isabound{i}{\isachardot}{\kern0pt}\ \isavar{ent}\ \isavar{{\isasymDelta}}\ {\isacharparenleft}{\kern0pt}\isavar{sS}\ {\isacharparenleft}{\kern0pt}\isavar{{\isasymsigma}}\ \isabound{i}{\isacharparenright}{\kern0pt}{\isacharparenright}{\kern0pt}{\isacharsemicolon}{\kern0pt}\ \isavar{{\isasymsigma}}\ \isavar{K}\ {\isacharequal}{\kern0pt}\ \isavar{U}{\isacharsemicolon}{\kern0pt}\ \isavar{ent}\ \isavar{{\isasymDelta}}\ {\isacharparenleft}{\kern0pt}\isaconst{gset{\isacharunderscore}{\kern0pt}ops{\isachardot}{\kern0pt}gml{\isacharunderscore}{\kern0pt}Univ{\isadigit{0}}}\ \isavar{sEq}\ \isavar{sMem}\ \isavar{sAll}\ \isavar{U}{\isacharparenright}{\kern0pt}{\isasymrbrakk}\ {\isasymLongrightarrow}\ \isavar{ent}\ \isavar{{\isasymDelta}}\ {\isacharparenleft}{\kern0pt}\isaconst{gset{\isacharunderscore}{\kern0pt}ops{\isachardot}{\kern0pt}gtg{\isacharunderscore}{\kern0pt}R}\ \isavar{sEq}\ \isavar{sMem}\ \isavar{sAll}\ \isavar{K}\ \isavar{{\isasymsigma}}\ {\isacharparenleft}{\kern0pt}\isaconst{zf{\isacharunderscore}{\kern0pt}syntax{\isachardot}{\kern0pt}zf{\isacharunderscore}{\kern0pt}ac}\ {\isasymlbrace}\isaconst{roNot}{\isasymrbrace}\ {\isasymlbrace}\isaconst{roOr}{\isasymrbrace}\ {\isasymlbrace}\isaconst{roEq}{\isasymrbrace}\ {\isadigit{1}}{\isadigit{0}}\ {\isadigit{1}}{\isadigit{1}}{\isacharparenright}{\kern0pt}{\isacharparenright}{\kern0pt}}%
}%
\SNIP{Hybrids-Paper-Statements:context:gtg-pibC+1-0}{%
\isakeywordONE{context}\isamarkupfalse%
\ gtg{\isacharunderscore}{\kern0pt}pibC%
}%
\SNIP{Hybrids-Paper-Statements:thm:gtg-univ-zfc+1-0}{%
\isakeywordONE{thm}\isamarkupfalse%
\ gtg{\isacharunderscore}{\kern0pt}univ{\isacharunderscore}{\kern0pt}zfc%
\isanewline%
}%
\SNIP{Hybrids-Paper-Statements:thm:gtg-univ-zfc+1-1}{%
\isa{{\isasymlbrakk}\isaconst{gtg{\isacharunderscore}{\kern0pt}pibC}\ \isavar{sS}\ \isavar{sEq}\ \isavar{sMem}\ \isavar{sAll}\ \isavar{W}\ \isavar{HS}\ \isavar{ent}\ \isavar{sEmp}\ \isavar{sPair}\ \isavar{sUni}\ \isavar{sPow}\ \isavar{sSep}\ \isavar{sRep}\ \isavar{sCh}{\isacharsemicolon}{\kern0pt}\ \isaconst{wfcW}\ \isavar{W}\ \isavar{{\isasymDelta}}{\isacharsemicolon}{\kern0pt}\ \isavar{ent}\ \isavar{{\isasymDelta}}\ {\isacharparenleft}{\kern0pt}\isavar{sS}\ \isavar{U}{\isacharparenright}{\kern0pt}{\isacharsemicolon}{\kern0pt}\ \isavar{ent}\ \isavar{{\isasymDelta}}\ {\isacharparenleft}{\kern0pt}\isaconst{gset{\isacharunderscore}{\kern0pt}ops{\isachardot}{\kern0pt}gml{\isacharunderscore}{\kern0pt}Univ{\isadigit{0}}}\ \isavar{sEq}\ \isavar{sMem}\ \isavar{sAll}\ \isavar{U}{\isacharparenright}{\kern0pt}{\isacharsemicolon}{\kern0pt}\ \isaconst{gtg{\isacharunderscore}{\kern0pt}zfcax}\ \isavar{ax}{\isasymrbrakk}\ {\isasymLongrightarrow}\ \isavar{ent}\ \isavar{{\isasymDelta}}\ {\isacharparenleft}{\kern0pt}\isaconst{gzms}\ {\isacharbrackleft}{\kern0pt}\isavar{U}{\isacharbrackright}{\kern0pt}\ {\isasymdownharpoonleft}\ \isaconst{gset{\isacharunderscore}{\kern0pt}ops{\isachardot}{\kern0pt}gz{\isacharunderscore}{\kern0pt}tr}\ \isavar{sEq}\ \isavar{sMem}\ \isavar{sAll}\ {\isacharparenleft}{\kern0pt}\isaconst{gtg{\isacharunderscore}{\kern0pt}rz}\ {\isadigit{0}}\ \isavar{ax}{\isacharparenright}{\kern0pt}{\isacharparenright}{\kern0pt}}%
}%
\SNIP{Hybrids-Paper-Statements:context:gz-fpmodel-core+1-0}{%
\isakeywordONE{context}\isamarkupfalse%
\ gz{\isacharunderscore}{\kern0pt}fpmodel{\isacharunderscore}{\kern0pt}core%
}%
\SNIP{Hybrids-Paper-Statements:thm:gtg-univ-zfc-true+1-0}{%
\isakeywordONE{thm}\isamarkupfalse%
\ gtg{\isacharunderscore}{\kern0pt}univ{\isacharunderscore}{\kern0pt}zfc{\isacharunderscore}{\kern0pt}true%
\isanewline%
}%
\SNIP{Hybrids-Paper-Statements:thm:gtg-univ-zfc-true+1-1}{%
\isa{{\isasymlbrakk}\isaconst{gz{\isacharunderscore}{\kern0pt}fpmodel{\isacharunderscore}{\kern0pt}core}\ \isavar{mem}\ \isavar{memp}\ \isavar{mpair}\ \isavar{muni}\ \isavar{mpow}\ \isavar{mrep}\ \isavar{msep}\ \isavar{momg}\ \isavar{mch}\ \isavar{gzh}\ \isavar{gzv}{\isacharsemicolon}{\kern0pt}\ \isaconst{gzf{\isacharunderscore}{\kern0pt}frm{\isachardot}{\kern0pt}gml{\isacharunderscore}{\kern0pt}psat}\ \isavar{mem}\ {\isacharparenleft}{\kern0pt}{\isasymlambda}{\isacharunderscore}{\kern0pt}{\isachardot}{\kern0pt}\ \isavar{u}{\isacharparenright}{\kern0pt}\ \isaconst{gml{\isacharunderscore}{\kern0pt}uZ}\ \isaconst{True}{\isacharsemicolon}{\kern0pt}\ \isaconst{gtg{\isacharunderscore}{\kern0pt}zfcax}\ \isavar{ax}{\isasymrbrakk}\ {\isasymLongrightarrow}\ \isaconst{gtg{\isacharunderscore}{\kern0pt}zv}\ {\isacharparenleft}{\kern0pt}{\isasymlambda}\isabound{z}{\isachardot}{\kern0pt}\ \isavar{mem}\ \isabound{z}\ \isavar{u}{\isacharparenright}{\kern0pt}\ \isavar{mem}\ \isavar{{\isasymeta}}\ \isavar{ax}}%
}%
\SNIP{Hybrids-Paper-Statements:thm:gtg-chain-top-zfc+1-0}{%
\isakeywordONE{thm}\isamarkupfalse%
\ gtg{\isacharunderscore}{\kern0pt}chain{\isacharunderscore}{\kern0pt}top{\isacharunderscore}{\kern0pt}zfc%
\isanewline%
}%
\SNIP{Hybrids-Paper-Statements:thm:gtg-chain-top-zfc+1-1}{%
\isa{{\isasymlbrakk}\isaconst{gz{\isacharunderscore}{\kern0pt}fpmodel{\isacharunderscore}{\kern0pt}core}\ \isavar{mem}\ \isavar{memp}\ \isavar{mpair}\ \isavar{muni}\ \isavar{mpow}\ \isavar{mrep}\ \isavar{msep}\ \isavar{momg}\ \isavar{mch}\ \isavar{gzh}\ \isavar{gzv}{\isacharsemicolon}{\kern0pt}\ \isaconst{gtg{\isacharunderscore}{\kern0pt}chain}\ \isavar{mem}\ {\isacharparenleft}{\kern0pt}\isaconst{Suc}\ {\isacharparenleft}{\kern0pt}\isaconst{Suc}\ \isavar{k}{\isacharparenright}{\kern0pt}{\isacharparenright}{\kern0pt}{\isasymrbrakk}\ {\isasymLongrightarrow}\ {\isasymexists}\isabound{u}{\isachardot}{\kern0pt}\ \isaconst{gzf{\isacharunderscore}{\kern0pt}frm{\isachardot}{\kern0pt}gml{\isacharunderscore}{\kern0pt}psat}\ \isavar{mem}\ {\isacharparenleft}{\kern0pt}{\isasymlambda}{\isacharunderscore}{\kern0pt}{\isachardot}{\kern0pt}\ \isabound{u}{\isacharparenright}{\kern0pt}\ \isaconst{gml{\isacharunderscore}{\kern0pt}uZ}\ \isaconst{True}\ {\isasymand}\ \isaconst{gtg{\isacharunderscore}{\kern0pt}zv}\ {\isacharparenleft}{\kern0pt}{\isasymlambda}\isabound{z}{\isachardot}{\kern0pt}\ \isavar{mem}\ \isabound{z}\ \isabound{u}{\isacharparenright}{\kern0pt}\ \isavar{mem}\ \isavar{{\isasymeta}}\ {\isacharparenleft}{\kern0pt}\isaconst{gtg{\isacharunderscore}{\kern0pt}cT}\ \isavar{k}{\isacharparenright}{\kern0pt}\ {\isasymand}\ {\isacharparenleft}{\kern0pt}{\isasymforall}\isabound{ax}{\isachardot}{\kern0pt}\ \isaconst{gtg{\isacharunderscore}{\kern0pt}zfcax}\ \isabound{ax}\ {\isasymlongrightarrow}\ \isaconst{gtg{\isacharunderscore}{\kern0pt}zv}\ {\isacharparenleft}{\kern0pt}{\isasymlambda}\isabound{z}{\isachardot}{\kern0pt}\ \isavar{mem}\ \isabound{z}\ \isabound{u}{\isacharparenright}{\kern0pt}\ \isavar{mem}\ \isavar{{\isasymeta}}\ \isabound{ax}{\isacharparenright}{\kern0pt}}%
}%
\SNIP{Hybrids-Paper-Statements:context:cz-zfa+1-0}{%
\isakeywordONE{context}\isamarkupfalse%
\ cz{\isacharunderscore}{\kern0pt}zfa%
}%
\SNIP{Hybrids-Paper-Statements:thm:gtgc-ConE-fin+1-0}{%
\isakeywordONE{thm}\isamarkupfalse%
\ gtgc{\isacharunderscore}{\kern0pt}ConE{\isacharunderscore}{\kern0pt}fin%
\isanewline%
}%
\SNIP{Hybrids-Paper-Statements:thm:gtgc-ConE-fin+1-1}{%
\isa{{\isasymlbrakk}\isaconst{cz{\isacharunderscore}{\kern0pt}zfa}\ \isavar{sS}\ \isavar{sEq}\ \isavar{sMem}\ \isavar{sAll}\ \isavar{W}\ \isavar{HS}\ \isavar{ent}\ \isavar{sPair}\ \isavar{sUni}\ \isavar{sSep}\ \isavar{sEmp}\ \isavar{sRep}\ \isavar{sPow}\ \isavar{sCh}{\isacharsemicolon}{\kern0pt}\ {\isasymAnd}\isabound{{\isasymDelta}}{\isachardot}{\kern0pt}\ \isaconst{wfcW}\ \isavar{W}\ \isabound{{\isasymDelta}}\ {\isasymLongrightarrow}\ \isavar{ent}\ \isabound{{\isasymDelta}}\ {\isacharparenleft}{\kern0pt}\isaconst{gset{\isacharunderscore}{\kern0pt}ops{\isachardot}{\kern0pt}gz{\isacharunderscore}{\kern0pt}tr}\ \isavar{sEq}\ \isavar{sMem}\ \isavar{sAll}\ {\isacharparenleft}{\kern0pt}\isaconst{zf{\isacharunderscore}{\kern0pt}syntax{\isachardot}{\kern0pt}zf{\isacharunderscore}{\kern0pt}inf}\ {\isasymlbrace}\isaconst{roNot}{\isasymrbrace}\ {\isasymlbrace}\isaconst{roOr}{\isasymrbrace}\ {\isasymlbrace}\isaconst{roEq}{\isasymrbrace}\ {\isadigit{1}}{\isadigit{0}}\ {\isadigit{1}}{\isadigit{1}}{\isacharparenright}{\kern0pt}{\isacharparenright}{\kern0pt}{\isacharsemicolon}{\kern0pt}\ {\isasymAnd}\isabound{{\isasymphi}}{\isachardot}{\kern0pt}\ \isabound{{\isasymphi}}\ {\isasymin}\ \isaconst{set}\ \isavar{Ps}\ {\isasymLongrightarrow}\ \isaconst{zf{\isacharunderscore}{\kern0pt}syntax{\isachardot}{\kern0pt}zz{\isacharunderscore}{\kern0pt}zwf}\ {\isasymlbrace}\isaconst{roNot}{\isasymrbrace}\ {\isasymlbrace}\isaconst{roOr}{\isasymrbrace}\ {\isasymlbrace}\isaconst{roEq}{\isasymrbrace}\ {\isadigit{1}}{\isadigit{0}}\ {\isadigit{1}}{\isadigit{1}}\ \isabound{{\isasymphi}}\ {\isasymand}\ \isaconst{Syntax{\isacharunderscore}{\kern0pt}Term{\isachardot}{\kern0pt}closed}\ \isabound{{\isasymphi}}\ {\isasymand}\ {\isacharparenleft}{\kern0pt}{\isasymforall}\isabound{{\isasymDelta}}{\isachardot}{\kern0pt}\ \isaconst{wfcW}\ \isavar{W}\ \isabound{{\isasymDelta}}\ {\isasymlongrightarrow}\ \isavar{ent}\ \isabound{{\isasymDelta}}\ {\isacharparenleft}{\kern0pt}\isaconst{gset{\isacharunderscore}{\kern0pt}ops{\isachardot}{\kern0pt}gz{\isacharunderscore}{\kern0pt}tr}\ \isavar{sEq}\ \isavar{sMem}\ \isavar{sAll}\ \isabound{{\isasymphi}}{\isacharparenright}{\kern0pt}{\isacharparenright}{\kern0pt}{\isasymrbrakk}\ {\isasymLongrightarrow}\ \isavar{ent}\ {\isasymemptyset}\ {\isacharparenleft}{\kern0pt}\isaconst{rga{\isachardot}{\kern0pt}ConOf}\ {\isacharparenleft}{\kern0pt}\isaconst{rga{\isachardot}{\kern0pt}iChkD}\ {\isacharparenleft}{\kern0pt}\isaconst{rga{\isachardot}{\kern0pt}drvChkIdxG}\ {\isacharparenleft}{\kern0pt}\isaconst{rga{\isachardot}{\kern0pt}gtgc{\isacharunderscore}{\kern0pt}tbl}\ \isavar{Ps}{\isacharparenright}{\kern0pt}{\isacharparenright}{\kern0pt}{\isacharparenright}{\kern0pt}\ \isaconst{rga{\isachardot}{\kern0pt}cz{\isacharunderscore}{\kern0pt}badE}{\isacharparenright}{\kern0pt}}%
}%
\SNIP{Hybrids-Paper-Statements:context:fo-struct+1-0}{%
\isakeywordONE{context}\isamarkupfalse%
\ fo{\isacharunderscore}{\kern0pt}struct%
}%
\SNIP{Hybrids-Paper-Statements:thm:satx-iff-def+1-0}{%
\isakeywordONE{thm}\isamarkupfalse%
\ satx{\isacharunderscore}{\kern0pt}iff{\isacharunderscore}{\kern0pt}def%
\isanewline%
}%
\SNIP{Hybrids-Paper-Statements:thm:satx-iff-def+1-1}{%
\isa{\isaconst{fo{\isacharunderscore}{\kern0pt}struct}\ \isavar{W}\ \isavar{HS}\ \isavar{ent}\ \isavar{Dm}\ \isavar{Eq}\ \isavar{Qf}\ \isavar{Ep}\ \isavar{ehC}\ \isavar{etC}\ \isavar{E{\isadigit{0}}{\isachardot}{\kern0pt}{\isadigit{0}}}\ \isavar{Cn}\ \isavar{At}\ {\isasymLongrightarrow}\ \isaconst{satx{\isacharunderscore}{\kern0pt}iff}\ \isavar{a}\ \isavar{b}\ {\isasymequiv}\ {\isacharparenleft}{\kern0pt}\isavar{a}\ \isactrlbold {\isasymlongrightarrow}\ \isavar{b}{\isacharparenright}{\kern0pt}\ \isactrlbold {\isasymand}\ {\isacharparenleft}{\kern0pt}\isavar{b}\ \isactrlbold {\isasymlongrightarrow}\ \isavar{a}{\isacharparenright}{\kern0pt}}%
}%
\SNIP{Hybrids-Paper-Statements:thm:satx-axNeg-def+1-0}{%
\isakeywordONE{thm}\isamarkupfalse%
\ satx{\isacharunderscore}{\kern0pt}axNeg{\isacharunderscore}{\kern0pt}def%
\isanewline%
}%
\SNIP{Hybrids-Paper-Statements:thm:satx-axNeg-def+1-1}{%
\isa{\isaconst{fo{\isacharunderscore}{\kern0pt}struct}\ \isavar{W}\ \isavar{HS}\ \isavar{ent}\ \isavar{Dm}\ \isavar{Eq}\ \isavar{Qf}\ \isavar{Ep}\ \isavar{ehC}\ \isavar{etC}\ \isavar{E{\isadigit{0}}{\isachardot}{\kern0pt}{\isadigit{0}}}\ \isavar{Cn}\ \isavar{At}\ {\isasymLongrightarrow}\ \isaconst{fo{\isacharunderscore}{\kern0pt}struct{\isachardot}{\kern0pt}satx{\isacharunderscore}{\kern0pt}axNeg}\ \isavar{Qf}\ \isavar{Ep}\ \isavar{At}\ {\isasymequiv}\ \isactrlbold A\ \isactrlbold {\isasymcdot}\ {\isacharparenleft}{\kern0pt}\isactrlbold {\isasymlambda}\isavar{Qf}\ {\isacharparenleft}{\kern0pt}\isactrlbold {\isasymlambda}\isaconst{satx{\isacharunderscore}{\kern0pt}iff}\ {\isacharparenleft}{\kern0pt}\isaconst{fo{\isacharunderscore}{\kern0pt}struct{\isachardot}{\kern0pt}zsx{\isacharunderscore}{\kern0pt}Sat}\ \isavar{Qf}\ \isavar{Ep}\ \isavar{At}\ {\isacharparenleft}{\kern0pt}\isaconst{rga{\isachardot}{\kern0pt}mkNegS}\ {\isacharparenleft}{\kern0pt}\isaconst{trmVar}\ {\isadigit{1}}{\isacharparenright}{\kern0pt}{\isacharparenright}{\kern0pt}\ \isactrlbold v\isactrlsub {\isadigit{0}}{\isacharparenright}{\kern0pt}\ {\isacharparenleft}{\kern0pt}\isactrlbold {\isasymnot}\isaconst{fo{\isacharunderscore}{\kern0pt}struct{\isachardot}{\kern0pt}zsx{\isacharunderscore}{\kern0pt}Sat}\ \isavar{Qf}\ \isavar{Ep}\ \isavar{At}\ {\isacharparenleft}{\kern0pt}\isaconst{trmVar}\ {\isadigit{1}}{\isacharparenright}{\kern0pt}\ \isactrlbold v\isactrlsub {\isadigit{0}}{\isacharparenright}{\kern0pt}{\isacharparenright}{\kern0pt}{\isacharparenright}{\kern0pt}}%
}%
\SNIP{Hybrids-Paper-Statements:thm:satx-axOr-def+1-0}{%
\isakeywordONE{thm}\isamarkupfalse%
\ satx{\isacharunderscore}{\kern0pt}axOr{\isacharunderscore}{\kern0pt}def%
\isanewline%
}%
\SNIP{Hybrids-Paper-Statements:thm:satx-axOr-def+1-1}{%
\isa{\isaconst{fo{\isacharunderscore}{\kern0pt}struct}\ \isavar{W}\ \isavar{HS}\ \isavar{ent}\ \isavar{Dm}\ \isavar{Eq}\ \isavar{Qf}\ \isavar{Ep}\ \isavar{ehC}\ \isavar{etC}\ \isavar{E{\isadigit{0}}{\isachardot}{\kern0pt}{\isadigit{0}}}\ \isavar{Cn}\ \isavar{At}\ {\isasymLongrightarrow}\ \isaconst{fo{\isacharunderscore}{\kern0pt}struct{\isachardot}{\kern0pt}satx{\isacharunderscore}{\kern0pt}axOr}\ \isavar{Qf}\ \isavar{Ep}\ \isavar{At}\ {\isasymequiv}\ \isactrlbold A\ \isactrlbold {\isasymcdot}\ {\isacharparenleft}{\kern0pt}\isactrlbold {\isasymlambda}\isactrlbold A\ \isactrlbold {\isasymcdot}\ {\isacharparenleft}{\kern0pt}\isactrlbold {\isasymlambda}\isavar{Qf}\ {\isacharparenleft}{\kern0pt}\isactrlbold {\isasymlambda}\isaconst{satx{\isacharunderscore}{\kern0pt}iff}\ {\isacharparenleft}{\kern0pt}\isaconst{fo{\isacharunderscore}{\kern0pt}struct{\isachardot}{\kern0pt}zsx{\isacharunderscore}{\kern0pt}Sat}\ \isavar{Qf}\ \isavar{Ep}\ \isavar{At}\ {\isacharparenleft}{\kern0pt}\isaconst{rga{\isachardot}{\kern0pt}mkOrS}\ {\isacharparenleft}{\kern0pt}\isaconst{trmVar}\ {\isadigit{2}}{\isacharparenright}{\kern0pt}\ {\isacharparenleft}{\kern0pt}\isaconst{trmVar}\ {\isadigit{1}}{\isacharparenright}{\kern0pt}{\isacharparenright}{\kern0pt}\ \isactrlbold v\isactrlsub {\isadigit{0}}{\isacharparenright}{\kern0pt}\ {\isacharparenleft}{\kern0pt}\isaconst{fo{\isacharunderscore}{\kern0pt}struct{\isachardot}{\kern0pt}zsx{\isacharunderscore}{\kern0pt}Sat}\ \isavar{Qf}\ \isavar{Ep}\ \isavar{At}\ {\isacharparenleft}{\kern0pt}\isaconst{trmVar}\ {\isadigit{2}}{\isacharparenright}{\kern0pt}\ \isactrlbold v\isactrlsub {\isadigit{0}}\ \isactrlbold {\isasymor}\ \isaconst{fo{\isacharunderscore}{\kern0pt}struct{\isachardot}{\kern0pt}zsx{\isacharunderscore}{\kern0pt}Sat}\ \isavar{Qf}\ \isavar{Ep}\ \isavar{At}\ {\isacharparenleft}{\kern0pt}\isaconst{trmVar}\ {\isadigit{1}}{\isacharparenright}{\kern0pt}\ \isactrlbold v\isactrlsub {\isadigit{0}}{\isacharparenright}{\kern0pt}{\isacharparenright}{\kern0pt}{\isacharparenright}{\kern0pt}{\isacharparenright}{\kern0pt}}%
}%
\SNIP{Hybrids-Paper-Statements:thm:satx-axAll-def+1-0}{%
\isakeywordONE{thm}\isamarkupfalse%
\ satx{\isacharunderscore}{\kern0pt}axAll{\isacharunderscore}{\kern0pt}def%
\isanewline%
}%
\SNIP{Hybrids-Paper-Statements:thm:satx-axAll-def+1-1}{%
\isa{\isaconst{fo{\isacharunderscore}{\kern0pt}struct}\ \isavar{W}\ \isavar{HS}\ \isavar{ent}\ \isavar{Dm}\ \isavar{Eq}\ \isavar{Qf}\ \isavar{Ep}\ \isavar{ehC}\ \isavar{etC}\ \isavar{E{\isadigit{0}}{\isachardot}{\kern0pt}{\isadigit{0}}}\ \isavar{Cn}\ \isavar{At}\ {\isasymLongrightarrow}\ \isaconst{fo{\isacharunderscore}{\kern0pt}struct{\isachardot}{\kern0pt}satx{\isacharunderscore}{\kern0pt}axAll}\ \isavar{Qf}\ \isavar{Ep}\ \isavar{At}\ {\isasymequiv}\ \isactrlbold A\ \isactrlbold {\isasymcdot}\ {\isacharparenleft}{\kern0pt}\isactrlbold {\isasymlambda}\isavar{Qf}\ {\isacharparenleft}{\kern0pt}\isactrlbold {\isasymlambda}\isaconst{satx{\isacharunderscore}{\kern0pt}iff}\ {\isacharparenleft}{\kern0pt}\isaconst{fo{\isacharunderscore}{\kern0pt}struct{\isachardot}{\kern0pt}zsx{\isacharunderscore}{\kern0pt}Sat}\ \isavar{Qf}\ \isavar{Ep}\ \isavar{At}\ {\isacharparenleft}{\kern0pt}\isaconst{rga{\isachardot}{\kern0pt}zsx{\isacharunderscore}{\kern0pt}mkAll}\ {\isacharparenleft}{\kern0pt}\isaconst{trmVar}\ {\isadigit{1}}{\isacharparenright}{\kern0pt}{\isacharparenright}{\kern0pt}\ \isactrlbold v\isactrlsub {\isadigit{0}}{\isacharparenright}{\kern0pt}\ {\isacharparenleft}{\kern0pt}\isavar{Qf}\ {\isacharparenleft}{\kern0pt}\isactrlbold {\isasymlambda}\isaconst{fo{\isacharunderscore}{\kern0pt}struct{\isachardot}{\kern0pt}zsx{\isacharunderscore}{\kern0pt}Sat}\ \isavar{Qf}\ \isavar{Ep}\ \isavar{At}\ {\isacharparenleft}{\kern0pt}\isaconst{trmVar}\ {\isadigit{2}}{\isacharparenright}{\kern0pt}\ {\isacharparenleft}{\kern0pt}\isavar{Ep}\ \isactrlbold v\isactrlsub {\isadigit{0}}\ {\isacharparenleft}{\kern0pt}\isaconst{trmVar}\ {\isadigit{1}}{\isacharparenright}{\kern0pt}{\isacharparenright}{\kern0pt}{\isacharparenright}{\kern0pt}{\isacharparenright}{\kern0pt}{\isacharparenright}{\kern0pt}{\isacharparenright}{\kern0pt}}%
}%
\SNIP{Hybrids-Paper-Statements:context:kur-fo+1-0}{%
\isakeywordONE{context}\isamarkupfalse%
\ kur{\isacharunderscore}{\kern0pt}fo%
}%
\SNIP{Hybrids-Paper-Statements:thm:satx-axIn-def+1-0}{%
\isakeywordONE{thm}\isamarkupfalse%
\ satx{\isacharunderscore}{\kern0pt}axIn{\isacharunderscore}{\kern0pt}def%
\isanewline%
}%
\SNIP{Hybrids-Paper-Statements:thm:satx-axIn-def+1-1}{%
\isa{\isaconst{kur{\isacharunderscore}{\kern0pt}fo}\ \isavar{sS}\ \isavar{sEq}\ \isavar{sMem}\ \isavar{sAll}\ \isavar{W}\ \isavar{HS}\ \isavar{ent}\ \isavar{sPair}\ \isavar{sUni}\ \isavar{sSep}\ \isavar{sEmp}\ \isavar{sRep}\ {\isasymLongrightarrow}\ \isaconst{kur{\isacharunderscore}{\kern0pt}fo{\isachardot}{\kern0pt}satx{\isacharunderscore}{\kern0pt}axIn}\ \isavar{sEq}\ \isavar{sMem}\ \isavar{sAll}\ \isavar{sPair}\ \isavar{sUni}\ \isavar{sSep}\ \isavar{sEmp}\ \isavar{sRep}\ {\isasymequiv}\ \isactrlbold A\ \isactrlbold {\isasymcdot}\ {\isacharparenleft}{\kern0pt}\isactrlbold {\isasymlambda}\isactrlbold A\ \isactrlbold {\isasymcdot}\ {\isacharparenleft}{\kern0pt}\isactrlbold {\isasymlambda}\isavar{sAll}\ {\isacharparenleft}{\kern0pt}\isactrlbold {\isasymlambda}\isaconst{kst{\isachardot}{\kern0pt}satx{\isacharunderscore}{\kern0pt}iff}\ {\isacharparenleft}{\kern0pt}\isaconst{fo{\isacharunderscore}{\kern0pt}struct{\isachardot}{\kern0pt}zsx{\isacharunderscore}{\kern0pt}Sat}\ \isavar{sAll}\ {\isacharparenleft}{\kern0pt}{\isasymlambda}\isabound{x}\ \isabound{e}{\isachardot}{\kern0pt}\ \isavar{sPair}\ {\isacharparenleft}{\kern0pt}\isavar{sPair}\ \isabound{x}\ \isabound{x}{\isacharparenright}{\kern0pt}\ {\isacharparenleft}{\kern0pt}\isavar{sPair}\ \isabound{x}\ \isabound{e}{\isacharparenright}{\kern0pt}{\isacharparenright}{\kern0pt}\ {\isacharparenleft}{\kern0pt}\isaconst{kur{\isacharunderscore}{\kern0pt}fo{\isachardot}{\kern0pt}zsx{\isacharunderscore}{\kern0pt}At}\ \isavar{sEq}\ \isavar{sMem}\ \isavar{sAll}\ \isavar{sPair}\ \isavar{sUni}\ \isavar{sSep}\ \isavar{sEmp}\ \isavar{sRep}{\isacharparenright}{\kern0pt}\ {\isacharparenleft}{\kern0pt}\isaconst{rga{\isachardot}{\kern0pt}zsx{\isacharunderscore}{\kern0pt}mkIn}\ {\isacharparenleft}{\kern0pt}\isaconst{rga{\isachardot}{\kern0pt}zsx{\isacharunderscore}{\kern0pt}vc}\ {\isacharparenleft}{\kern0pt}\isaconst{trmVar}\ {\isadigit{2}}{\isacharparenright}{\kern0pt}{\isacharparenright}{\kern0pt}\ {\isacharparenleft}{\kern0pt}\isaconst{rga{\isachardot}{\kern0pt}zsx{\isacharunderscore}{\kern0pt}vc}\ {\isacharparenleft}{\kern0pt}\isaconst{trmVar}\ {\isadigit{1}}{\isacharparenright}{\kern0pt}{\isacharparenright}{\kern0pt}{\isacharparenright}{\kern0pt}\ \isactrlbold v\isactrlsub {\isadigit{0}}{\isacharparenright}{\kern0pt}\ {\isacharparenleft}{\kern0pt}\isavar{sMem}\ {\isacharparenleft}{\kern0pt}\isaconst{fo{\isacharunderscore}{\kern0pt}env{\isachardot}{\kern0pt}prj}\ {\isacharparenleft}{\kern0pt}\isaconst{kur{\isacharunderscore}{\kern0pt}set{\isachardot}{\kern0pt}kur{\isacharunderscore}{\kern0pt}eh}\ \isavar{sMem}\ \isavar{sAll}\ \isavar{sUni}\ \isavar{sSep}{\isacharparenright}{\kern0pt}\ {\isacharparenleft}{\kern0pt}\isaconst{kur{\isacharunderscore}{\kern0pt}set{\isachardot}{\kern0pt}kur{\isacharunderscore}{\kern0pt}et}\ \isavar{sEq}\ \isavar{sMem}\ \isavar{sAll}\ \isavar{sUni}\ \isavar{sSep}{\isacharparenright}{\kern0pt}\ \isavar{sEmp}\ {\isacharparenleft}{\kern0pt}\isaconst{kur{\isacharunderscore}{\kern0pt}cnd{\isachardot}{\kern0pt}kc{\isacharunderscore}{\kern0pt}Cn}\ \isavar{sPair}\ \isavar{sUni}\ \isavar{sSep}\ \isavar{sEmp}\ \isavar{sRep}{\isacharparenright}{\kern0pt}\ {\isacharparenleft}{\kern0pt}\isaconst{trmVar}\ {\isadigit{2}}{\isacharparenright}{\kern0pt}\ \isactrlbold v\isactrlsub {\isadigit{0}}{\isacharparenright}{\kern0pt}\ {\isacharparenleft}{\kern0pt}\isaconst{fo{\isacharunderscore}{\kern0pt}env{\isachardot}{\kern0pt}prj}\ {\isacharparenleft}{\kern0pt}\isaconst{kur{\isacharunderscore}{\kern0pt}set{\isachardot}{\kern0pt}kur{\isacharunderscore}{\kern0pt}eh}\ \isavar{sMem}\ \isavar{sAll}\ \isavar{sUni}\ \isavar{sSep}{\isacharparenright}{\kern0pt}\ {\isacharparenleft}{\kern0pt}\isaconst{kur{\isacharunderscore}{\kern0pt}set{\isachardot}{\kern0pt}kur{\isacharunderscore}{\kern0pt}et}\ \isavar{sEq}\ \isavar{sMem}\ \isavar{sAll}\ \isavar{sUni}\ \isavar{sSep}{\isacharparenright}{\kern0pt}\ \isavar{sEmp}\ {\isacharparenleft}{\kern0pt}\isaconst{kur{\isacharunderscore}{\kern0pt}cnd{\isachardot}{\kern0pt}kc{\isacharunderscore}{\kern0pt}Cn}\ \isavar{sPair}\ \isavar{sUni}\ \isavar{sSep}\ \isavar{sEmp}\ \isavar{sRep}{\isacharparenright}{\kern0pt}\ {\isacharparenleft}{\kern0pt}\isaconst{trmVar}\ {\isadigit{1}}{\isacharparenright}{\kern0pt}\ \isactrlbold v\isactrlsub {\isadigit{0}}{\isacharparenright}{\kern0pt}{\isacharparenright}{\kern0pt}{\isacharparenright}{\kern0pt}{\isacharparenright}{\kern0pt}{\isacharparenright}{\kern0pt}}%
}%
\SNIP{Hybrids-Paper-Statements:thm:satx-axEq-def+1-0}{%
\isakeywordONE{thm}\isamarkupfalse%
\ satx{\isacharunderscore}{\kern0pt}axEq{\isacharunderscore}{\kern0pt}def%
\isanewline%
}%
\SNIP{Hybrids-Paper-Statements:thm:satx-axEq-def+1-1}{%
\isa{\isaconst{kur{\isacharunderscore}{\kern0pt}fo}\ \isavar{sS}\ \isavar{sEq}\ \isavar{sMem}\ \isavar{sAll}\ \isavar{W}\ \isavar{HS}\ \isavar{ent}\ \isavar{sPair}\ \isavar{sUni}\ \isavar{sSep}\ \isavar{sEmp}\ \isavar{sRep}\ {\isasymLongrightarrow}\ \isaconst{kur{\isacharunderscore}{\kern0pt}fo{\isachardot}{\kern0pt}satx{\isacharunderscore}{\kern0pt}axEq}\ \isavar{sEq}\ \isavar{sMem}\ \isavar{sAll}\ \isavar{sPair}\ \isavar{sUni}\ \isavar{sSep}\ \isavar{sEmp}\ \isavar{sRep}\ {\isasymequiv}\ \isactrlbold A\ \isactrlbold {\isasymcdot}\ {\isacharparenleft}{\kern0pt}\isactrlbold {\isasymlambda}\isactrlbold A\ \isactrlbold {\isasymcdot}\ {\isacharparenleft}{\kern0pt}\isactrlbold {\isasymlambda}\isavar{sAll}\ {\isacharparenleft}{\kern0pt}\isactrlbold {\isasymlambda}\isaconst{kst{\isachardot}{\kern0pt}satx{\isacharunderscore}{\kern0pt}iff}\ {\isacharparenleft}{\kern0pt}\isaconst{fo{\isacharunderscore}{\kern0pt}struct{\isachardot}{\kern0pt}zsx{\isacharunderscore}{\kern0pt}Sat}\ \isavar{sAll}\ {\isacharparenleft}{\kern0pt}{\isasymlambda}\isabound{x}\ \isabound{e}{\isachardot}{\kern0pt}\ \isavar{sPair}\ {\isacharparenleft}{\kern0pt}\isavar{sPair}\ \isabound{x}\ \isabound{x}{\isacharparenright}{\kern0pt}\ {\isacharparenleft}{\kern0pt}\isavar{sPair}\ \isabound{x}\ \isabound{e}{\isacharparenright}{\kern0pt}{\isacharparenright}{\kern0pt}\ {\isacharparenleft}{\kern0pt}\isaconst{kur{\isacharunderscore}{\kern0pt}fo{\isachardot}{\kern0pt}zsx{\isacharunderscore}{\kern0pt}At}\ \isavar{sEq}\ \isavar{sMem}\ \isavar{sAll}\ \isavar{sPair}\ \isavar{sUni}\ \isavar{sSep}\ \isavar{sEmp}\ \isavar{sRep}{\isacharparenright}{\kern0pt}\ {\isacharparenleft}{\kern0pt}\isaconst{rga{\isachardot}{\kern0pt}mkEqS}\ {\isacharparenleft}{\kern0pt}\isaconst{rga{\isachardot}{\kern0pt}zsx{\isacharunderscore}{\kern0pt}vc}\ {\isacharparenleft}{\kern0pt}\isaconst{trmVar}\ {\isadigit{2}}{\isacharparenright}{\kern0pt}{\isacharparenright}{\kern0pt}\ {\isacharparenleft}{\kern0pt}\isaconst{rga{\isachardot}{\kern0pt}zsx{\isacharunderscore}{\kern0pt}vc}\ {\isacharparenleft}{\kern0pt}\isaconst{trmVar}\ {\isadigit{1}}{\isacharparenright}{\kern0pt}{\isacharparenright}{\kern0pt}{\isacharparenright}{\kern0pt}\ \isactrlbold v\isactrlsub {\isadigit{0}}{\isacharparenright}{\kern0pt}\ {\isacharparenleft}{\kern0pt}\isavar{sEq}\ {\isacharparenleft}{\kern0pt}\isaconst{fo{\isacharunderscore}{\kern0pt}env{\isachardot}{\kern0pt}prj}\ {\isacharparenleft}{\kern0pt}\isaconst{kur{\isacharunderscore}{\kern0pt}set{\isachardot}{\kern0pt}kur{\isacharunderscore}{\kern0pt}eh}\ \isavar{sMem}\ \isavar{sAll}\ \isavar{sUni}\ \isavar{sSep}{\isacharparenright}{\kern0pt}\ {\isacharparenleft}{\kern0pt}\isaconst{kur{\isacharunderscore}{\kern0pt}set{\isachardot}{\kern0pt}kur{\isacharunderscore}{\kern0pt}et}\ \isavar{sEq}\ \isavar{sMem}\ \isavar{sAll}\ \isavar{sUni}\ \isavar{sSep}{\isacharparenright}{\kern0pt}\ \isavar{sEmp}\ {\isacharparenleft}{\kern0pt}\isaconst{kur{\isacharunderscore}{\kern0pt}cnd{\isachardot}{\kern0pt}kc{\isacharunderscore}{\kern0pt}Cn}\ \isavar{sPair}\ \isavar{sUni}\ \isavar{sSep}\ \isavar{sEmp}\ \isavar{sRep}{\isacharparenright}{\kern0pt}\ {\isacharparenleft}{\kern0pt}\isaconst{trmVar}\ {\isadigit{2}}{\isacharparenright}{\kern0pt}\ \isactrlbold v\isactrlsub {\isadigit{0}}{\isacharparenright}{\kern0pt}\ {\isacharparenleft}{\kern0pt}\isaconst{fo{\isacharunderscore}{\kern0pt}env{\isachardot}{\kern0pt}prj}\ {\isacharparenleft}{\kern0pt}\isaconst{kur{\isacharunderscore}{\kern0pt}set{\isachardot}{\kern0pt}kur{\isacharunderscore}{\kern0pt}eh}\ \isavar{sMem}\ \isavar{sAll}\ \isavar{sUni}\ \isavar{sSep}{\isacharparenright}{\kern0pt}\ {\isacharparenleft}{\kern0pt}\isaconst{kur{\isacharunderscore}{\kern0pt}set{\isachardot}{\kern0pt}kur{\isacharunderscore}{\kern0pt}et}\ \isavar{sEq}\ \isavar{sMem}\ \isavar{sAll}\ \isavar{sUni}\ \isavar{sSep}{\isacharparenright}{\kern0pt}\ \isavar{sEmp}\ {\isacharparenleft}{\kern0pt}\isaconst{kur{\isacharunderscore}{\kern0pt}cnd{\isachardot}{\kern0pt}kc{\isacharunderscore}{\kern0pt}Cn}\ \isavar{sPair}\ \isavar{sUni}\ \isavar{sSep}\ \isavar{sEmp}\ \isavar{sRep}{\isacharparenright}{\kern0pt}\ {\isacharparenleft}{\kern0pt}\isaconst{trmVar}\ {\isadigit{1}}{\isacharparenright}{\kern0pt}\ \isactrlbold v\isactrlsub {\isadigit{0}}{\isacharparenright}{\kern0pt}{\isacharparenright}{\kern0pt}{\isacharparenright}{\kern0pt}{\isacharparenright}{\kern0pt}{\isacharparenright}{\kern0pt}}%
}%
\SNIP{Hybrids-Paper-Statements:thm:satx-axTarski-def+1-0}{%
\isakeywordONE{thm}\isamarkupfalse%
\ satx{\isacharunderscore}{\kern0pt}axTarski{\isacharunderscore}{\kern0pt}def%
\isanewline%
}%
\SNIP{Hybrids-Paper-Statements:thm:satx-axTarski-def+1-1}{%
\isa{\isaconst{kur{\isacharunderscore}{\kern0pt}fo}\ \isavar{sS}\ \isavar{sEq}\ \isavar{sMem}\ \isavar{sAll}\ \isavar{W}\ \isavar{HS}\ \isavar{ent}\ \isavar{sPair}\ \isavar{sUni}\ \isavar{sSep}\ \isavar{sEmp}\ \isavar{sRep}\ {\isasymLongrightarrow}\ \isaconst{kur{\isacharunderscore}{\kern0pt}fo{\isachardot}{\kern0pt}satx{\isacharunderscore}{\kern0pt}axTarski}\ \isavar{sEq}\ \isavar{sMem}\ \isavar{sAll}\ \isavar{sPair}\ \isavar{sUni}\ \isavar{sSep}\ \isavar{sEmp}\ \isavar{sRep}\ {\isasymequiv}\ \isaconst{kur{\isacharunderscore}{\kern0pt}fo{\isachardot}{\kern0pt}satx{\isacharunderscore}{\kern0pt}axIn}\ \isavar{sEq}\ \isavar{sMem}\ \isavar{sAll}\ \isavar{sPair}\ \isavar{sUni}\ \isavar{sSep}\ \isavar{sEmp}\ \isavar{sRep}\ \isactrlbold {\isasymand}\ \isaconst{kur{\isacharunderscore}{\kern0pt}fo{\isachardot}{\kern0pt}satx{\isacharunderscore}{\kern0pt}axEq}\ \isavar{sEq}\ \isavar{sMem}\ \isavar{sAll}\ \isavar{sPair}\ \isavar{sUni}\ \isavar{sSep}\ \isavar{sEmp}\ \isavar{sRep}\ \isactrlbold {\isasymand}\ \isaconst{fo{\isacharunderscore}{\kern0pt}struct{\isachardot}{\kern0pt}satx{\isacharunderscore}{\kern0pt}axNeg}\ \isavar{sAll}\ {\isacharparenleft}{\kern0pt}{\isasymlambda}\isabound{x}\ \isabound{e}{\isachardot}{\kern0pt}\ \isavar{sPair}\ {\isacharparenleft}{\kern0pt}\isavar{sPair}\ \isabound{x}\ \isabound{x}{\isacharparenright}{\kern0pt}\ {\isacharparenleft}{\kern0pt}\isavar{sPair}\ \isabound{x}\ \isabound{e}{\isacharparenright}{\kern0pt}{\isacharparenright}{\kern0pt}\ {\isacharparenleft}{\kern0pt}\isaconst{kur{\isacharunderscore}{\kern0pt}fo{\isachardot}{\kern0pt}zsx{\isacharunderscore}{\kern0pt}At}\ \isavar{sEq}\ \isavar{sMem}\ \isavar{sAll}\ \isavar{sPair}\ \isavar{sUni}\ \isavar{sSep}\ \isavar{sEmp}\ \isavar{sRep}{\isacharparenright}{\kern0pt}\ \isactrlbold {\isasymand}\ \isaconst{fo{\isacharunderscore}{\kern0pt}struct{\isachardot}{\kern0pt}satx{\isacharunderscore}{\kern0pt}axOr}\ \isavar{sAll}\ {\isacharparenleft}{\kern0pt}{\isasymlambda}\isabound{x}\ \isabound{e}{\isachardot}{\kern0pt}\ \isavar{sPair}\ {\isacharparenleft}{\kern0pt}\isavar{sPair}\ \isabound{x}\ \isabound{x}{\isacharparenright}{\kern0pt}\ {\isacharparenleft}{\kern0pt}\isavar{sPair}\ \isabound{x}\ \isabound{e}{\isacharparenright}{\kern0pt}{\isacharparenright}{\kern0pt}\ {\isacharparenleft}{\kern0pt}\isaconst{kur{\isacharunderscore}{\kern0pt}fo{\isachardot}{\kern0pt}zsx{\isacharunderscore}{\kern0pt}At}\ \isavar{sEq}\ \isavar{sMem}\ \isavar{sAll}\ \isavar{sPair}\ \isavar{sUni}\ \isavar{sSep}\ \isavar{sEmp}\ \isavar{sRep}{\isacharparenright}{\kern0pt}\ \isactrlbold {\isasymand}\ \isaconst{fo{\isacharunderscore}{\kern0pt}struct{\isachardot}{\kern0pt}satx{\isacharunderscore}{\kern0pt}axAll}\ \isavar{sAll}\ {\isacharparenleft}{\kern0pt}{\isasymlambda}\isabound{x}\ \isabound{e}{\isachardot}{\kern0pt}\ \isavar{sPair}\ {\isacharparenleft}{\kern0pt}\isavar{sPair}\ \isabound{x}\ \isabound{x}{\isacharparenright}{\kern0pt}\ {\isacharparenleft}{\kern0pt}\isavar{sPair}\ \isabound{x}\ \isabound{e}{\isacharparenright}{\kern0pt}{\isacharparenright}{\kern0pt}\ {\isacharparenleft}{\kern0pt}\isaconst{kur{\isacharunderscore}{\kern0pt}fo{\isachardot}{\kern0pt}zsx{\isacharunderscore}{\kern0pt}At}\ \isavar{sEq}\ \isavar{sMem}\ \isavar{sAll}\ \isavar{sPair}\ \isavar{sUni}\ \isavar{sSep}\ \isavar{sEmp}\ \isavar{sRep}{\isacharparenright}{\kern0pt}}%
}%
\SNIP{Hybrids-Paper-Statements:setup:8035c38477bdd65c-0-0}{%
hps{\isacharunderscore}{\kern0pt}prefer\ {\isacharbrackleft}{\kern0pt}{\isachardoublequote}{\kern0pt}grk{\isacharunderscore}{\kern0pt}ex{\isacharunderscore}{\kern0pt}A{\isadigit{0}}{\isachardoublequote}{\kern0pt}{\isacharcomma}{\kern0pt}\ {\isachardoublequote}{\kern0pt}grk{\isacharunderscore}{\kern0pt}ex{\isacharunderscore}{\kern0pt}id{\isachardoublequote}{\kern0pt}{\isacharcomma}{\kern0pt}\ {\isachardoublequote}{\kern0pt}gpg{\isacharunderscore}{\kern0pt}ctl{\isacharunderscore}{\kern0pt}PiNN{\isachardoublequote}{\kern0pt}{\isacharbrackright}{\kern0pt}%
}%
\SNIP{Hybrids-Paper-Statements:setup:8035c38477bdd65c-0}{%
\isakeywordONE{setup}\isamarkupfalse%
\ {\Cartouche{Hybrids-Paper-Statements:setup:8035c38477bdd65c}{0}{0}}%
\endisatagML
{\isafoldML}%
\isadelimML
\endisadelimML%
}%
\SNIP{Hybrids-Paper-Statements:context:rga+4-0}{%
\isakeywordONE{context}\isamarkupfalse%
\ rga%
}%
\SNIP{Hybrids-Paper-Statements:thm:sgm-pg-def-0}{%
\isakeywordONE{thm}\isamarkupfalse%
\ sgm{\isacharunderscore}{\kern0pt}pg{\isacharunderscore}{\kern0pt}def%
\isanewline%
}%
\SNIP{Hybrids-Paper-Statements:thm:sgm-pg-def-1}{%
\isa{\isaconst{sgm{\isacharunderscore}{\kern0pt}pg}\ \isavar{slt}\ \isavar{sR}\ \isavar{E}\ \isavar{ar}\ \isavar{lv}\ \isavar{ante}\ \isavar{X}\ {\isacharequal}{\kern0pt}\ {\isacharparenleft}{\kern0pt}\isaconst{sri{\isacharunderscore}{\kern0pt}host}\ \isavar{slt}\ \isavar{sR}\ \isavar{E}\ \isavar{ar}\ \isavar{lv}\ \isavar{ante}\ \isavar{X}\ {\isasymand}\ \isaconst{n{\isadigit{2}}pr}\ {\isacharparenleft}{\kern0pt}{\isasymlambda}\isabound{x}\ \isabound{y}{\isachardot}{\kern0pt}\ {\isasymlbrace}\isaconst{try{\isacharunderscore}{\kern0pt}rule}\ {\isacharparenleft}{\kern0pt}\isaconst{sri{\isacharunderscore}{\kern0pt}host{\isachardot}{\kern0pt}sri{\isacharunderscore}{\kern0pt}derives}\ \isavar{E}\ \isavar{ar}\ \isavar{ante}\ \isavar{X}\ {\isacharparenleft}{\kern0pt}{\isasymlambda}{\isacharunderscore}{\kern0pt}\ {\isacharunderscore}{\kern0pt}{\isachardot}{\kern0pt}\ {\isacharbrackleft}{\kern0pt}{\isacharbrackright}{\kern0pt}{\isacharparenright}{\kern0pt}{\isacharparenright}{\kern0pt}\ \isabound{x}\ \isabound{y}{\isasymrbrace}{\isacharparenright}{\kern0pt}\ {\isasymand}\ {\isacharparenleft}{\kern0pt}{\isasymforall}\isabound{c}{\isachardot}{\kern0pt}\ \isaconst{wftx}\ \isavar{E}\ \isabound{c}\ {\isasymlongrightarrow}\ \isaconst{prf{\isacharunderscore}{\kern0pt}derives{\isachardot}{\kern0pt}entails}\ {\isacharparenleft}{\kern0pt}\isaconst{sri{\isacharunderscore}{\kern0pt}host{\isachardot}{\kern0pt}sri{\isacharunderscore}{\kern0pt}derives}\ \isavar{E}\ \isavar{ar}\ \isavar{ante}\ \isavar{X}\ {\isacharparenleft}{\kern0pt}{\isasymlambda}{\isacharunderscore}{\kern0pt}\ {\isacharunderscore}{\kern0pt}{\isachardot}{\kern0pt}\ {\isacharbrackleft}{\kern0pt}{\isacharbrackright}{\kern0pt}{\isacharparenright}{\kern0pt}{\isacharparenright}{\kern0pt}\ {\isasymemptyset}\ \isabound{c}\ {\isacharequal}{\kern0pt}\ {\isacharparenleft}{\kern0pt}{\isasymexists}\isabound{s}{\isachardot}{\kern0pt}\ \isaconst{sri{\isacharunderscore}{\kern0pt}host{\isachardot}{\kern0pt}rko}\ \isavar{E}\ \isavar{ar}\ \isavar{lv}\ \isavar{ante}\ \isavar{X}\ {\isacharparenleft}{\kern0pt}{\isasymlambda}{\isacharunderscore}{\kern0pt}\ {\isacharunderscore}{\kern0pt}{\isachardot}{\kern0pt}\ {\isacharbrackleft}{\kern0pt}{\isacharbrackright}{\kern0pt}{\isacharparenright}{\kern0pt}\ {\isacharparenleft}{\kern0pt}\isaconst{sri{\isacharunderscore}{\kern0pt}host{\isachardot}{\kern0pt}sri{\isacharunderscore}{\kern0pt}L}\ \isavar{slt}\ \isavar{E}\ \isavar{ar}\ \isavar{lv}\ \isavar{ante}\ \isavar{X}\ {\isacharparenleft}{\kern0pt}{\isasymlambda}{\isacharunderscore}{\kern0pt}\ {\isacharunderscore}{\kern0pt}{\isachardot}{\kern0pt}\ {\isacharbrackleft}{\kern0pt}{\isacharbrackright}{\kern0pt}{\isacharparenright}{\kern0pt}{\isacharparenright}{\kern0pt}\ {\isacharparenleft}{\kern0pt}{\isasymlambda}{\isacharunderscore}{\kern0pt}{\isachardot}{\kern0pt}\ \isaconst{True}{\isacharparenright}{\kern0pt}\ \isabound{s}\ \isabound{c}\ {\isasymlbrace}\isaconst{True}{\isasymrbrace}{\isacharparenright}{\kern0pt}{\isacharparenright}{\kern0pt}{\isacharparenright}{\kern0pt}}%
}%
\SNIP{Hybrids-Paper-Statements:thm:sgm-pg-iff-0}{%
\isakeywordONE{thm}\isamarkupfalse%
\ sgm{\isacharunderscore}{\kern0pt}pg{\isacharunderscore}{\kern0pt}iff%
\isanewline%
}%
\SNIP{Hybrids-Paper-Statements:thm:sgm-pg-iff-1}{%
\isa{{\isasymlbrakk}\isaconst{sri{\isacharunderscore}{\kern0pt}host}\ \isavar{slt}\ \isavar{sR}\ \isavar{E}\ \isavar{ar}\ \isavar{lv}\ \isavar{ante}\ \isavar{X}{\isacharsemicolon}{\kern0pt}\ \isaconst{n{\isadigit{2}}pr}\ {\isacharparenleft}{\kern0pt}{\isasymlambda}\isabound{x}\ \isabound{y}{\isachardot}{\kern0pt}\ {\isasymlbrace}\isaconst{try{\isacharunderscore}{\kern0pt}rule}\ {\isacharparenleft}{\kern0pt}\isaconst{sri{\isacharunderscore}{\kern0pt}host{\isachardot}{\kern0pt}sri{\isacharunderscore}{\kern0pt}derives}\ \isavar{E}\ \isavar{ar}\ \isavar{ante}\ \isavar{X}\ {\isacharparenleft}{\kern0pt}{\isasymlambda}{\isacharunderscore}{\kern0pt}\ {\isacharunderscore}{\kern0pt}{\isachardot}{\kern0pt}\ {\isacharbrackleft}{\kern0pt}{\isacharbrackright}{\kern0pt}{\isacharparenright}{\kern0pt}{\isacharparenright}{\kern0pt}\ \isabound{x}\ \isabound{y}{\isasymrbrace}{\isacharparenright}{\kern0pt}{\isacharsemicolon}{\kern0pt}\ \isaconst{sri{\isacharunderscore}{\kern0pt}ordv}\ \isavar{slt}\ \isavar{sR}{\isasymrbrakk}\ {\isasymLongrightarrow}\ \isaconst{sgm{\isacharunderscore}{\kern0pt}pg}\ \isavar{slt}\ \isavar{sR}\ \isavar{E}\ \isavar{ar}\ \isavar{lv}\ \isavar{ante}\ \isavar{X}\ {\isacharequal}{\kern0pt}\ \isaconst{sri{\isacharunderscore}{\kern0pt}sound}\ \isavar{slt}\ \isavar{sR}\ \isavar{E}\ \isavar{ar}\ \isavar{lv}\ \isavar{ante}\ \isavar{X}}%
}%
\SNIP{Hybrids-Paper-Statements:thm:sgm-pg0-def-0}{%
\isakeywordONE{thm}\isamarkupfalse%
\ sgm{\isacharunderscore}{\kern0pt}pg{\isadigit{0}}{\isacharunderscore}{\kern0pt}def%
\isanewline%
}%
\SNIP{Hybrids-Paper-Statements:thm:sgm-pg0-def-1}{%
\isa{\isaconst{sgm{\isacharunderscore}{\kern0pt}pg{\isadigit{0}}}\ \isavar{S}\ {\isacharequal}{\kern0pt}\ {\isacharparenleft}{\kern0pt}\isaconst{gsem}\ \isavar{S}\ {\isasymand}\ \isaconst{n{\isadigit{2}}pr}\ {\isacharparenleft}{\kern0pt}{\isasymlambda}\isabound{x}\ \isabound{y}{\isachardot}{\kern0pt}\ {\isasymlbrace}\isaconst{try{\isacharunderscore}{\kern0pt}rule}\ \isavar{S}\ \isabound{x}\ \isabound{y}{\isasymrbrace}{\isacharparenright}{\kern0pt}\ {\isasymand}\ {\isacharparenleft}{\kern0pt}{\isasymforall}\isabound{c}{\isachardot}{\kern0pt}\ \isaconst{wft}\ \isabound{c}\ {\isasymlongrightarrow}\ \isaconst{prf{\isacharunderscore}{\kern0pt}derives{\isachardot}{\kern0pt}entails}\ \isavar{S}\ {\isasymemptyset}\ \isabound{c}\ {\isacharequal}{\kern0pt}\ {\isacharparenleft}{\kern0pt}{\isasymexists}\isabound{s}{\isachardot}{\kern0pt}\ \isaconst{gsem{\isachardot}{\kern0pt}gwosr}\ \isavar{S}\ \isabound{s}\ \isabound{c}\ {\isasymlbrace}\isaconst{True}{\isasymrbrace}{\isacharparenright}{\kern0pt}{\isacharparenright}{\kern0pt}{\isacharparenright}{\kern0pt}}%
}%
\SNIP{Hybrids-Paper-Statements:thm:sgm-rga-proof-grounded-0}{%
\isakeywordONE{thm}\isamarkupfalse%
\ sgm{\isacharunderscore}{\kern0pt}rga{\isacharunderscore}{\kern0pt}proof{\isacharunderscore}{\kern0pt}grounded%
\isanewline%
}%
\SNIP{Hybrids-Paper-Statements:thm:sgm-rga-proof-grounded-1}{%
\isa{\isaconst{sgm{\isacharunderscore}{\kern0pt}pg{\isadigit{0}}}\ \isaconst{derives}}%
}%
\SNIP{Hybrids-Paper-Statements:thm:sgm-iga-proof-grounded-0}{%
\isakeywordONE{thm}\isamarkupfalse%
\ sgm{\isacharunderscore}{\kern0pt}iga{\isacharunderscore}{\kern0pt}proof{\isacharunderscore}{\kern0pt}grounded%
\isanewline%
}%
\SNIP{Hybrids-Paper-Statements:thm:sgm-iga-proof-grounded-1}{%
\isa{\isaconst{sgm{\isacharunderscore}{\kern0pt}pg{\isadigit{0}}}\ \isaconst{gi{\isachardot}{\kern0pt}derives}}%
}%
\SNIP{Hybrids-Paper-Statements:thm:grk-pg-0}{%
\isakeywordONE{thm}\isamarkupfalse%
\ grk{\isacharunderscore}{\kern0pt}pg%
\isanewline%
}%
\SNIP{Hybrids-Paper-Statements:thm:grk-pg-1}{%
\isa{\isaconst{sgm{\isacharunderscore}{\kern0pt}pg}\ \isaconst{sri{\isacharunderscore}{\kern0pt}nlt}\ \isaconst{sri{\isacharunderscore}{\kern0pt}nR}\ \isaconst{grk{\isacharunderscore}{\kern0pt}E}\ \isaconst{grk{\isacharunderscore}{\kern0pt}ar}\ \isaconst{grk{\isacharunderscore}{\kern0pt}lv}\ \isaconst{grk{\isacharunderscore}{\kern0pt}ante}\ \isaconst{sri{\isacharunderscore}{\kern0pt}noX}}%
}%
\SNIP{Hybrids-Paper-Statements:thm:rga-open-iff-0}{%
\isakeywordONE{thm}\isamarkupfalse%
\ rga{\isacharunderscore}{\kern0pt}open{\isacharunderscore}{\kern0pt}iff%
\isanewline%
}%
\SNIP{Hybrids-Paper-Statements:thm:rga-open-iff-1}{%
\isa{\isaconst{wft}\ \isavar{c}\ {\isasymLongrightarrow}\ {\isacharparenleft}{\kern0pt}{\isasymemptyset}\ {\isasymturnstile}\ \isavar{c}{\isacharparenright}{\kern0pt}\ {\isacharequal}{\kern0pt}\ {\isacharparenleft}{\kern0pt}{\isasymexists}\isabound{s}{\isachardot}{\kern0pt}\ \isaconst{osr}\ \isabound{s}\ \isavar{c}\ {\isasymlbrace}\isaconst{True}{\isasymrbrace}{\isacharparenright}{\kern0pt}}%
}%
\SNIP{Hybrids-Paper-Statements:thm:gi-gwosr-open-iff-0}{%
\isakeywordONE{thm}\isamarkupfalse%
\ gi{\isacharunderscore}{\kern0pt}gwosr{\isacharunderscore}{\kern0pt}open{\isacharunderscore}{\kern0pt}iff%
\isanewline%
}%
\SNIP{Hybrids-Paper-Statements:thm:gi-gwosr-open-iff-1}{%
\isa{\isaconst{wft}\ \isavar{c}\ {\isasymLongrightarrow}\ \isaconst{prf{\isacharunderscore}{\kern0pt}derives{\isachardot}{\kern0pt}entails}\ \isaconst{gi{\isachardot}{\kern0pt}derives}\ {\isasymemptyset}\ \isavar{c}\ {\isacharequal}{\kern0pt}\ {\isacharparenleft}{\kern0pt}{\isasymexists}\isabound{s}{\isachardot}{\kern0pt}\ \isaconst{gsem{\isachardot}{\kern0pt}gwosr}\ \isaconst{gi{\isachardot}{\kern0pt}derives}\ \isabound{s}\ \isavar{c}\ {\isasymlbrace}\isaconst{True}{\isasymrbrace}{\isacharparenright}{\kern0pt}}%
}%
\SNIP{Hybrids-Paper-Statements:thm:ex-oga-not-gsem-sound-0}{%
\isakeywordONE{thm}\isamarkupfalse%
\ ex{\isacharunderscore}{\kern0pt}oga{\isacharunderscore}{\kern0pt}not{\isacharunderscore}{\kern0pt}gsem{\isacharunderscore}{\kern0pt}sound%
\isanewline%
}%
\SNIP{Hybrids-Paper-Statements:thm:ex-oga-not-gsem-sound-1}{%
\isa{{\isasymnot}\ \isaconst{gsem{\isacharunderscore}{\kern0pt}sound}\ \isaconst{oga{\isachardot}{\kern0pt}derives}\ \isavar{X}}%
}%
\SNIP{Hybrids-Paper-Statements:context:sri-tab-rev+2-0}{%
\isakeywordONE{context}\isamarkupfalse%
\ sri{\isacharunderscore}{\kern0pt}tab{\isacharunderscore}{\kern0pt}rev%
}%
\SNIP{Hybrids-Paper-Statements:thm:sgm-noX-pg-0}{%
\isakeywordONE{thm}\isamarkupfalse%
\ sgm{\isacharunderscore}{\kern0pt}noX{\isacharunderscore}{\kern0pt}pg%
\isanewline%
}%
\SNIP{Hybrids-Paper-Statements:thm:sgm-noX-pg-1}{%
\isa{\isaconst{sgm{\isacharunderscore}{\kern0pt}pg}\ \isafree{slt}\ \isafree{sR}\ \isafree{E}\ \isafree{ar}\ \isafree{lv}\ \isafree{ante}\ \isaconst{sri{\isacharunderscore}{\kern0pt}noX}}%
}%
\SNIP{Hybrids-Paper-Statements:thm:sgm-noX-true-iff-0}{%
\isakeywordONE{thm}\isamarkupfalse%
\ sgm{\isacharunderscore}{\kern0pt}noX{\isacharunderscore}{\kern0pt}true{\isacharunderscore}{\kern0pt}iff%
\isanewline%
}%
\SNIP{Hybrids-Paper-Statements:thm:sgm-noX-true-iff-1}{%
\isa{\isaconst{wftx}\ \isafree{E}\ \isavar{c}\ {\isasymLongrightarrow}\ \isaconst{rkr{\isacharunderscore}{\kern0pt}ent}\ {\isasymemptyset}\ \isavar{c}\ {\isacharequal}{\kern0pt}\ {\isacharparenleft}{\kern0pt}{\isasymexists}\isabound{s}{\isachardot}{\kern0pt}\ \isaconst{sri{\isacharunderscore}{\kern0pt}host{\isachardot}{\kern0pt}rko}\ \isafree{E}\ \isafree{ar}\ \isafree{lv}\ \isafree{ante}\ \isaconst{sri{\isacharunderscore}{\kern0pt}noX}\ {\isacharparenleft}{\kern0pt}{\isasymlambda}{\isacharunderscore}{\kern0pt}\ {\isacharunderscore}{\kern0pt}{\isachardot}{\kern0pt}\ {\isacharbrackleft}{\kern0pt}{\isacharbrackright}{\kern0pt}{\isacharparenright}{\kern0pt}\ {\isacharparenleft}{\kern0pt}\isaconst{sri{\isacharunderscore}{\kern0pt}host{\isachardot}{\kern0pt}sri{\isacharunderscore}{\kern0pt}L}\ \isafree{slt}\ \isafree{E}\ \isafree{ar}\ \isafree{lv}\ \isafree{ante}\ \isaconst{sri{\isacharunderscore}{\kern0pt}noX}\ {\isacharparenleft}{\kern0pt}{\isasymlambda}{\isacharunderscore}{\kern0pt}\ {\isacharunderscore}{\kern0pt}{\isachardot}{\kern0pt}\ {\isacharbrackleft}{\kern0pt}{\isacharbrackright}{\kern0pt}{\isacharparenright}{\kern0pt}{\isacharparenright}{\kern0pt}\ {\isacharparenleft}{\kern0pt}{\isasymlambda}{\isacharunderscore}{\kern0pt}{\isachardot}{\kern0pt}\ \isaconst{True}{\isacharparenright}{\kern0pt}\ \isabound{s}\ \isavar{c}\ {\isasymlbrace}\isaconst{True}{\isasymrbrace}{\isacharparenright}{\kern0pt}}%
}%
\SNIP{Hybrids-Paper-Statements:thm:sgm-noX-re-0}{%
\isakeywordONE{thm}\isamarkupfalse%
\ sgm{\isacharunderscore}{\kern0pt}noX{\isacharunderscore}{\kern0pt}re%
\isanewline%
}%
\SNIP{Hybrids-Paper-Statements:thm:sgm-noX-re-1}{%
\isa{\isaconst{renp}\ {\isacharparenleft}{\kern0pt}{\isasymlambda}\isabound{z}{\isachardot}{\kern0pt}\ \isaconst{rkr{\isacharunderscore}{\kern0pt}ent}\ {\isacharparenleft}{\kern0pt}\isaconst{decode}\ {\isacharparenleft}{\kern0pt}\isaconst{cpx}\ \isabound{z}{\isacharparenright}{\kern0pt}{\isacharparenright}{\kern0pt}\ {\isacharparenleft}{\kern0pt}\isaconst{decode}\ {\isacharparenleft}{\kern0pt}\isaconst{cpy}\ \isabound{z}{\isacharparenright}{\kern0pt}{\isacharparenright}{\kern0pt}{\isacharparenright}{\kern0pt}}%
}%
\SNIP{Hybrids-Paper-Statements:context:sri-sound+2-0}{%
\isakeywordONE{context}\isamarkupfalse%
\ sri{\isacharunderscore}{\kern0pt}sound%
}%
\SNIP{Hybrids-Paper-Statements:thm:sri-true-iff-full-0}{%
\isakeywordONE{thm}\isamarkupfalse%
\ sri{\isacharunderscore}{\kern0pt}true{\isacharunderscore}{\kern0pt}iff{\isacharunderscore}{\kern0pt}full%
\isanewline%
}%
\SNIP{Hybrids-Paper-Statements:thm:sri-true-iff-full-1}{%
\isa{\isaconst{wftx}\ \isafree{E}\ \isavar{c}\ {\isasymLongrightarrow}\ {\isacharparenleft}{\kern0pt}{\isasymemptyset}\ {\isasymturnstile}\ \isavar{c}{\isacharparenright}{\kern0pt}\ {\isacharequal}{\kern0pt}\ {\isacharparenleft}{\kern0pt}{\isasymexists}\isabound{s}{\isachardot}{\kern0pt}\ \isaconst{rkof}\ \isaconst{kS{\isachardot}{\kern0pt}proves}\ \isabound{s}\ \isavar{c}\ {\isasymlbrace}\isaconst{True}{\isasymrbrace}{\isacharparenright}{\kern0pt}}%
}%
\SNIP{Hybrids-Paper-Statements:thm:sri-cert-full-0}{%
\isakeywordONE{thm}\isamarkupfalse%
\ sri{\isacharunderscore}{\kern0pt}cert{\isacharunderscore}{\kern0pt}full%
\isanewline%
}%
\SNIP{Hybrids-Paper-Statements:thm:sri-cert-full-1}{%
\isa{\isaconst{rkT}\ \isavar{s}\ \isavar{t}\ \isavar{r}\ {\isacharequal}{\kern0pt}\ \isaconst{rkof}\ \isaconst{kS{\isachardot}{\kern0pt}proves}\ \isavar{s}\ \isavar{t}\ \isavar{r}}%
}%
\SNIP{Hybrids-Paper-Statements:thm:sri-base-omega-true-0}{%
\isakeywordONE{thm}\isamarkupfalse%
\ sri{\isacharunderscore}{\kern0pt}base{\isacharunderscore}{\kern0pt}omega{\isacharunderscore}{\kern0pt}true%
\isanewline%
}%
\SNIP{Hybrids-Paper-Statements:thm:sri-base-omega-true-1}{%
\isa{{\isasymlbrakk}{\isasymemptyset}\ {\isasymturnstile}\ \isavar{c}{\isacharsemicolon}{\kern0pt}\ \isaconst{wft}\ \isavar{c}{\isasymrbrakk}\ {\isasymLongrightarrow}\ \isaconst{omv}\ \isavar{c}\ {\isasymlbrace}\isaconst{True}{\isasymrbrace}}%
}%
\SNIP{Hybrids-Paper-Statements:context:sri-host0+2-0}{%
\isakeywordONE{context}\isamarkupfalse%
\ sri{\isacharunderscore}{\kern0pt}host{\isadigit{0}}%
}%
\SNIP{Hybrids-Paper-Statements:thm:sri-not-gsem-sound-0}{%
\isakeywordONE{thm}\isamarkupfalse%
\ sri{\isacharunderscore}{\kern0pt}not{\isacharunderscore}{\kern0pt}gsem{\isacharunderscore}{\kern0pt}sound%
\isanewline%
}%
\SNIP{Hybrids-Paper-Statements:thm:sri-not-gsem-sound-1}{%
\isa{\isavar{k}\ {\isasymin}\ \isafree{E}\ {\isasymLongrightarrow}\ {\isasymnexists}\isabound{S}\ \isabound{X{\isacharprime}{\kern0pt}}{\isachardot}{\kern0pt}\ \isaconst{gsem{\isacharunderscore}{\kern0pt}sound}\ \isabound{S}\ \isabound{X{\isacharprime}{\kern0pt}}\ {\isasymand}\ {\isacharparenleft}{\kern0pt}{\isasymforall}\isabound{P}\ \isabound{{\isasymGamma}}\ \isabound{c}{\isachardot}{\kern0pt}\ \isaconst{sri{\isacharunderscore}{\kern0pt}derives}\ \isabound{P}\ \isabound{{\isasymGamma}}\ \isabound{c}\ {\isasymlongrightarrow}\ \isabound{S}\ \isabound{P}\ \isabound{{\isasymGamma}}\ \isabound{c}{\isacharparenright}{\kern0pt}}%
}%
\SNIP{Hybrids-Paper-Statements:setup:b5af53b649df3a5b-0-0}{%
hps{\isacharunderscore}{\kern0pt}prefer\ {\isacharbrackleft}{\kern0pt}{\isachardoublequote}{\kern0pt}gma{\isacharunderscore}{\kern0pt}ex{\isacharunderscore}{\kern0pt}A{\isadigit{0}}{\isachardoublequote}{\kern0pt}{\isacharcomma}{\kern0pt}\ {\isachardoublequote}{\kern0pt}gpg{\isacharunderscore}{\kern0pt}ctl{\isacharunderscore}{\kern0pt}idf{\isachardoublequote}{\kern0pt}{\isacharcomma}{\kern0pt}\ {\isachardoublequote}{\kern0pt}gpg{\isacharunderscore}{\kern0pt}ctl{\isacharunderscore}{\kern0pt}PiNN{\isachardoublequote}{\kern0pt}{\isacharbrackright}{\kern0pt}%
}%
\SNIP{Hybrids-Paper-Statements:setup:b5af53b649df3a5b-0}{%
\isakeywordONE{setup}\isamarkupfalse%
\ {\Cartouche{Hybrids-Paper-Statements:setup:b5af53b649df3a5b}{0}{0}}%
\endisatagML
{\isafoldML}%
\isadelimML
\endisadelimML
\isadelimdocument
\endisadelimdocument
\isatagdocument%
}%
\SNIP{Hybrids-Paper-Statements:thm:hyb1-full-recs-UNIV-0}{%
\isakeywordONE{thm}\isamarkupfalse%
\ hyb{\isadigit{1}}{\isacharunderscore}{\kern0pt}full{\isacharunderscore}{\kern0pt}recs{\isacharunderscore}{\kern0pt}UNIV%
\isanewline%
}%
\SNIP{Hybrids-Paper-Statements:thm:hyb1-full-recs-UNIV-1}{%
\isa{\isaconst{gzf{\isacharunderscore}{\kern0pt}full{\isacharunderscore}{\kern0pt}recs}\ {\isacharequal}{\kern0pt}\ \isaconst{UNIV}}%
}%
\SNIP{Hybrids-Paper-Statements:context:rga-syntax+4-0}{%
\isakeywordONE{context}\isamarkupfalse%
\ rga{\isacharunderscore}{\kern0pt}syntax%
}%
\SNIP{Hybrids-Paper-Statements:thm:hyb1-rga-0}{%
\isakeywordONE{thm}\isamarkupfalse%
\ hyb{\isadigit{1}}{\isacharunderscore}{\kern0pt}rga%
\isanewline%
}%
\SNIP{Hybrids-Paper-Statements:thm:hyb1-rga-1}{%
\isa{\isaconst{prf{\isacharunderscore}{\kern0pt}derives{\isachardot}{\kern0pt}entails}\ \isaconst{rga{\isachardot}{\kern0pt}derives}\ \isavar{H}\ \isavar{c}\ {\isasymLongrightarrow}\ \isaconst{gtg{\isacharunderscore}{\kern0pt}ent}\ \isaconst{UNIV}\ \isaconst{TwA}\ \isavar{H}\ \isavar{c}}%
}%
\SNIP{Hybrids-Paper-Statements:thm:hyb1-zfc-0}{%
\isakeywordONE{thm}\isamarkupfalse%
\ hyb{\isadigit{1}}{\isacharunderscore}{\kern0pt}zfc%
\isanewline%
}%
\SNIP{Hybrids-Paper-Statements:thm:hyb1-zfc-1}{%
\isa{{\isasymlbrakk}\isaconst{prf{\isacharunderscore}{\kern0pt}derives{\isachardot}{\kern0pt}valid}\ {\isacharparenleft}{\kern0pt}\isaconst{zf{\isacharunderscore}{\kern0pt}syntax{\isachardot}{\kern0pt}derives}\ {\isasymlbrace}\isaconst{roNot}{\isasymrbrace}\ {\isasymlbrace}\isaconst{roOr}{\isasymrbrace}\ {\isasymlbrace}\isaconst{roEq}{\isasymrbrace}\ {\isadigit{1}}{\isadigit{0}}\ {\isadigit{1}}{\isadigit{1}}\ \isavar{wac}{\isacharparenright}{\kern0pt}\ \isavar{P}{\isacharsemicolon}{\kern0pt}\ \isaconst{zf{\isacharunderscore}{\kern0pt}syntax{\isachardot}{\kern0pt}zz{\isacharunderscore}{\kern0pt}zwf{\isacharunderscore}{\kern0pt}prf}\ {\isasymlbrace}\isaconst{roNot}{\isasymrbrace}\ {\isasymlbrace}\isaconst{roOr}{\isasymrbrace}\ {\isasymlbrace}\isaconst{roEq}{\isasymrbrace}\ {\isadigit{1}}{\isadigit{0}}\ {\isadigit{1}}{\isadigit{1}}\ \isavar{P}{\isacharsemicolon}{\kern0pt}\ \isavar{P}\ {\isasymC}{\isasymlbrakk}{\isacharbraceleft}{\kern0pt}{\isacharbar}{\kern0pt}{\isacharbar}{\kern0pt}{\isacharbraceright}{\kern0pt}\ {\isasymturnstile}\ \isavar{c}{\isasymrbrakk}{\isacharsemicolon}{\kern0pt}\ {\isasymAnd}\isabound{i}{\isachardot}{\kern0pt}\ {\isasymnot}\ \isaconst{free}\ \isabound{i}\ \isavar{c}{\isasymrbrakk}\ {\isasymLongrightarrow}\ \isaconst{gtg{\isacharunderscore}{\kern0pt}ent}\ \isaconst{UNIV}\ \isaconst{TwA}\ {\isacharbraceleft}{\kern0pt}{\isacharbar}{\kern0pt}{\isacharbar}{\kern0pt}{\isacharbraceright}{\kern0pt}\ {\isacharparenleft}{\kern0pt}\isaconst{gset{\isacharunderscore}{\kern0pt}ops{\isachardot}{\kern0pt}gz{\isacharunderscore}{\kern0pt}tr}\ \isaconst{gzEq}\ \isaconst{gzMem}\ \isaconst{gzAll}\ \isavar{c}{\isacharparenright}{\kern0pt}}%
}%
\SNIP{Hybrids-Paper-Statements:thm:hyb1-ConS-0}{%
\isakeywordONE{thm}\isamarkupfalse%
\ hyb{\isadigit{1}}{\isacharunderscore}{\kern0pt}ConS%
\isanewline%
}%
\SNIP{Hybrids-Paper-Statements:thm:hyb1-ConS-1}{%
\isa{\isaconst{gtg{\isacharunderscore}{\kern0pt}ent}\ \isaconst{UNIV}\ \isaconst{TwA}\ {\isasymemptyset}\ {\isacharparenleft}{\kern0pt}\isaconst{rga{\isachardot}{\kern0pt}ConOf}\ {\isacharparenleft}{\kern0pt}\isaconst{rga{\isachardot}{\kern0pt}iChkD}\ {\isacharparenleft}{\kern0pt}\isaconst{rga{\isachardot}{\kern0pt}drvChkIdxG}\ \isaconst{rga{\isachardot}{\kern0pt}cz{\isacharunderscore}{\kern0pt}tblZFCS}{\isacharparenright}{\kern0pt}{\isacharparenright}{\kern0pt}\ \isaconst{rga{\isachardot}{\kern0pt}cz{\isacharunderscore}{\kern0pt}badE}{\isacharparenright}{\kern0pt}}%
}%
\SNIP{Hybrids-Paper-Statements:thm:hyb1-ConUA-0}{%
\isakeywordONE{thm}\isamarkupfalse%
\ hyb{\isadigit{1}}{\isacharunderscore}{\kern0pt}ConUA%
\isanewline%
}%
\SNIP{Hybrids-Paper-Statements:thm:hyb1-ConUA-1}{%
\isa{\isaconst{gtg{\isacharunderscore}{\kern0pt}ent}\ \isaconst{UNIV}\ \isaconst{TwA}\ {\isasymemptyset}\ {\isacharparenleft}{\kern0pt}\isaconst{rga{\isachardot}{\kern0pt}ConOf}\ {\isacharparenleft}{\kern0pt}\isaconst{rga{\isachardot}{\kern0pt}iChkD}\ {\isacharparenleft}{\kern0pt}\isaconst{rga{\isachardot}{\kern0pt}drvChkIdxG}\ {\isacharparenleft}{\kern0pt}\isaconst{rga{\isachardot}{\kern0pt}gtgc{\isacharunderscore}{\kern0pt}tbl}\ {\isacharbrackleft}{\kern0pt}\isaconst{gtg{\isacharunderscore}{\kern0pt}cAxA}{\isacharbrackright}{\kern0pt}{\isacharparenright}{\kern0pt}{\isacharparenright}{\kern0pt}{\isacharparenright}{\kern0pt}\ \isaconst{rga{\isachardot}{\kern0pt}cz{\isacharunderscore}{\kern0pt}badE}{\isacharparenright}{\kern0pt}}%
}%
\SNIP{Hybrids-Paper-Statements:thm:hyb1-types-0}{%
\isakeywordONE{thm}\isamarkupfalse%
\ hyb{\isadigit{1}}{\isacharunderscore}{\kern0pt}types%
\isanewline%
}%
\SNIP{Hybrids-Paper-Statements:thm:hyb1-types-1}{%
\isa{\isaconst{gml{\isacharunderscore}{\kern0pt}nat}\ \isaconst{gzS}\ \isaconst{gzEq}\ \isaconst{gzMem}\ \isaconst{gzAll}\ {\isacharparenleft}{\kern0pt}\isaconst{wftx}\ \isaconst{gzE}{\isacharparenright}{\kern0pt}\ {\isacharparenleft}{\kern0pt}\isaconst{hstepx}\ \isaconst{gzE}{\isacharparenright}{\kern0pt}\ {\isacharparenleft}{\kern0pt}\isaconst{gtg{\isacharunderscore}{\kern0pt}ent}\ \isaconst{UNIV}\ \isaconst{TwA}{\isacharparenright}{\kern0pt}\ \isaconst{gzEmp}\ \isaconst{gzPair}\ \isaconst{gzUni}\ \isaconst{gzPow}\ \isaconst{gzSep}\ \isaconst{gzRep}\ \isaconst{gzOmg}\isasep\isanewline%
}%
\SNIP{Hybrids-Paper-Statements:thm:hyb1-types-2}{%
\isaconst{gml{\isacharunderscore}{\kern0pt}der}\ {\isacharparenleft}{\kern0pt}\isaconst{JEl}\ {\isacharbrackleft}{\kern0pt}{\isacharbrackright}{\kern0pt}\ \isavar{c}\ {\isacharparenleft}{\kern0pt}\isaconst{gmlFin}\ {\isadigit{0}}{\isacharparenright}{\kern0pt}{\isacharparenright}{\kern0pt}\ {\isasymLongrightarrow}\ \isaconst{gtg{\isacharunderscore}{\kern0pt}ent}\ \isaconst{UNIV}\ \isaconst{TwA}\ {\isacharbraceleft}{\kern0pt}{\isacharbar}{\kern0pt}{\isacharbar}{\kern0pt}{\isacharbraceright}{\kern0pt}\ {\isacharparenleft}{\kern0pt}\isactrlbold {\isadigit{0}}\ \isactrlbold {\isacharequal}{\kern0pt}\ \isactrlbold {\isadigit{1}}{\isacharparenright}{\kern0pt}\isasep\isanewline%
}%
\SNIP{Hybrids-Paper-Statements:thm:hyb1-types-3}{%
\isaconst{gml{\isacharunderscore}{\kern0pt}der}\ {\isacharparenleft}{\kern0pt}\isaconst{JElEq}\ {\isacharbrackleft}{\kern0pt}{\isacharbrackright}{\kern0pt}\ \isaconst{gmlZero}\ {\isacharparenleft}{\kern0pt}\isaconst{gmlSuc}\ \isaconst{gmlZero}{\isacharparenright}{\kern0pt}\ \isaconst{gmlNat}{\isacharparenright}{\kern0pt}\ {\isasymLongrightarrow}\ \isaconst{gtg{\isacharunderscore}{\kern0pt}ent}\ \isaconst{UNIV}\ \isaconst{TwA}\ {\isacharbraceleft}{\kern0pt}{\isacharbar}{\kern0pt}{\isacharbar}{\kern0pt}{\isacharbraceright}{\kern0pt}\ {\isacharparenleft}{\kern0pt}\isactrlbold {\isadigit{0}}\ \isactrlbold {\isacharequal}{\kern0pt}\ \isactrlbold {\isadigit{1}}{\isacharparenright}{\kern0pt}\isasep\isanewline%
}%
\SNIP{Hybrids-Paper-Statements:thm:hyb1-types-4}{%
\isaconst{gmt{\isacharunderscore}{\kern0pt}der}\ {\isasyminfinity}\ {\isacharparenleft}{\kern0pt}\isaconst{gmtJEl}\ {\isacharbrackleft}{\kern0pt}{\isacharbrackright}{\kern0pt}\ \isavar{e}\ {\isacharparenleft}{\kern0pt}\isaconst{gmtFin}\ {\isadigit{0}}{\isacharparenright}{\kern0pt}{\isacharparenright}{\kern0pt}\ {\isasymLongrightarrow}\ \isaconst{gtg{\isacharunderscore}{\kern0pt}ent}\ \isaconst{UNIV}\ \isaconst{TwA}\ {\isacharbraceleft}{\kern0pt}{\isacharbar}{\kern0pt}{\isacharbar}{\kern0pt}{\isacharbraceright}{\kern0pt}\ {\isacharparenleft}{\kern0pt}\isactrlbold {\isadigit{0}}\ \isactrlbold {\isacharequal}{\kern0pt}\ \isactrlbold {\isadigit{1}}{\isacharparenright}{\kern0pt}\isasep\isanewline%
}%
\SNIP{Hybrids-Paper-Statements:thm:hyb1-types-5}{%
\isaconst{gmt{\isacharunderscore}{\kern0pt}der}\ {\isasyminfinity}\ {\isacharparenleft}{\kern0pt}\isaconst{gmtJElEq}\ {\isacharbrackleft}{\kern0pt}{\isacharbrackright}{\kern0pt}\ \isaconst{gmtZero}\ {\isacharparenleft}{\kern0pt}\isaconst{gmtSuc}\ \isaconst{gmtZero}{\isacharparenright}{\kern0pt}\ \isaconst{gmtNat}{\isacharparenright}{\kern0pt}\ {\isasymLongrightarrow}\ \isaconst{gtg{\isacharunderscore}{\kern0pt}ent}\ \isaconst{UNIV}\ \isaconst{TwA}\ {\isacharbraceleft}{\kern0pt}{\isacharbar}{\kern0pt}{\isacharbar}{\kern0pt}{\isacharbraceright}{\kern0pt}\ {\isacharparenleft}{\kern0pt}\isactrlbold {\isadigit{0}}\ \isactrlbold {\isacharequal}{\kern0pt}\ \isactrlbold {\isadigit{1}}{\isacharparenright}{\kern0pt}}%
}%
\SNIP{Hybrids-Paper-Statements:thm:gtg-gml-nat-0}{%
\isakeywordONE{thm}\isamarkupfalse%
\ gtg{\isacharunderscore}{\kern0pt}gml{\isacharunderscore}{\kern0pt}nat%
\isanewline%
}%
\SNIP{Hybrids-Paper-Statements:thm:gtg-gml-nat-1}{%
\isa{\isaconst{PInf}\ {\isasymin}\ \isavar{gp}\ {\isasymLongrightarrow}\ \isaconst{gml{\isacharunderscore}{\kern0pt}nat}\ \isaconst{gzS}\ \isaconst{gzEq}\ \isaconst{gzMem}\ \isaconst{gzAll}\ {\isacharparenleft}{\kern0pt}\isaconst{wftx}\ \isaconst{gzE}{\isacharparenright}{\kern0pt}\ {\isacharparenleft}{\kern0pt}\isaconst{hstepx}\ \isaconst{gzE}{\isacharparenright}{\kern0pt}\ {\isacharparenleft}{\kern0pt}\isaconst{gtg{\isacharunderscore}{\kern0pt}ent}\ \isavar{gp}\ \isavar{lv}{\isacharparenright}{\kern0pt}\ \isaconst{gzEmp}\ \isaconst{gzPair}\ \isaconst{gzUni}\ \isaconst{gzPow}\ \isaconst{gzSep}\ \isaconst{gzRep}\ \isaconst{gzOmg}}%
}%
\SNIP{Hybrids-Paper-Statements:context:rga+5-0}{%
\isakeywordONE{context}\isamarkupfalse%
\ rga%
}%
\SNIP{Hybrids-Paper-Statements:thm:hyb1-sound-0}{%
\isakeywordONE{thm}\isamarkupfalse%
\ hyb{\isadigit{1}}{\isacharunderscore}{\kern0pt}sound%
\isanewline%
}%
\SNIP{Hybrids-Paper-Statements:thm:hyb1-sound-1}{%
\isa{\isaconst{gtg{\isacharunderscore}{\kern0pt}modelA}\ \isavar{mem}\ \isavar{memp}\ \isavar{mpair}\ \isavar{muni}\ \isavar{mpow}\ \isavar{mrep}\ \isavar{msep}\ \isavar{momg}\ \isavar{mch}\ \isavar{gzh}\ \isavar{gzv}\ {\isasymLongrightarrow}\ {\isasymnot}\ \isaconst{gtg{\isacharunderscore}{\kern0pt}ent}\ \isaconst{UNIV}\ \isaconst{TwA}\ {\isacharbraceleft}{\kern0pt}{\isacharbar}{\kern0pt}{\isacharbar}{\kern0pt}{\isacharbraceright}{\kern0pt}\ {\isacharparenleft}{\kern0pt}\isactrlbold {\isadigit{0}}\ \isactrlbold {\isacharequal}{\kern0pt}\ \isactrlbold {\isadigit{1}}{\isacharparenright}{\kern0pt}\isasep\isanewline%
}%
\SNIP{Hybrids-Paper-Statements:thm:hyb1-sound-2}{%
{\isasymlbrakk}\isaconst{gtg{\isacharunderscore}{\kern0pt}modelA}\ \isavar{mem}\ \isavar{memp}\ \isavar{mpair}\ \isavar{muni}\ \isavar{mpow}\ \isavar{mrep}\ \isavar{msep}\ \isavar{momg}\ \isavar{mch}\ \isavar{gzh}\ \isavar{gzv}{\isacharsemicolon}{\kern0pt}\ \isaconst{gzf{\isacharunderscore}{\kern0pt}evalO}\ \isavar{mem}\ \isavar{memp}\ \isavar{mpair}\ \isavar{muni}\ \isavar{mpow}\ \isavar{mrep}\ \isavar{msep}\ \isavar{momg}\ \isavar{mch}\ \isavar{gzh}\ \isavar{gzv}{\isacharsemicolon}{\kern0pt}\ \isaconst{gtg{\isacharunderscore}{\kern0pt}ent}\ \isaconst{UNIV}\ \isaconst{TwA}\ {\isacharbraceleft}{\kern0pt}{\isacharbar}{\kern0pt}{\isacharbar}{\kern0pt}{\isacharbraceright}{\kern0pt}\ \isavar{c}{\isacharsemicolon}{\kern0pt}\ \isaconst{wft}\ \isavar{c}{\isacharsemicolon}{\kern0pt}\ \isaconst{Syntax{\isacharunderscore}{\kern0pt}Term{\isachardot}{\kern0pt}closed}\ \isavar{c}{\isasymrbrakk}\ {\isasymLongrightarrow}\ \isaconst{omv}\ \isavar{c}\ {\isasymlbrace}\isaconst{True}{\isasymrbrace}}%
}%
\SNIP{Hybrids-Paper-Statements:thm:gpg-hf-consistent-rga-0}{%
\isakeywordONE{thm}\isamarkupfalse%
\ gpg{\isacharunderscore}{\kern0pt}hf{\isacharunderscore}{\kern0pt}consistent{\isacharunderscore}{\kern0pt}rga%
\isanewline%
}%
\SNIP{Hybrids-Paper-Statements:thm:gpg-hf-consistent-rga-1}{%
\isa{\isaconst{gzf{\isacharunderscore}{\kern0pt}le}\ \isavar{gp}\ {\isacharbraceleft}{\kern0pt}\isaconst{PNind}{\isacharcomma}{\kern0pt}\ \isaconst{PFound}{\isacharbraceright}{\kern0pt}\ {\isasymLongrightarrow}\ {\isasymnot}\ \isaconst{gzf{\isacharunderscore}{\kern0pt}ent}\ \isavar{gp}\ {\isacharbraceleft}{\kern0pt}{\isacharbar}{\kern0pt}{\isacharbar}{\kern0pt}{\isacharbraceright}{\kern0pt}\ {\isacharparenleft}{\kern0pt}\isactrlbold {\isadigit{0}}\ \isactrlbold {\isacharequal}{\kern0pt}\ \isactrlbold {\isadigit{1}}{\isacharparenright}{\kern0pt}}%
}%
\SNIP{Hybrids-Paper-Statements:context:gzf-eval+2-0}{%
\isakeywordONE{context}\isamarkupfalse%
\ gzf{\isacharunderscore}{\kern0pt}eval%
}%
\SNIP{Hybrids-Paper-Statements:thm:hyb1-sound-full-0}{%
\isakeywordONE{thm}\isamarkupfalse%
\ hyb{\isadigit{1}}{\isacharunderscore}{\kern0pt}sound{\isacharunderscore}{\kern0pt}full%
\isanewline%
}%
\SNIP{Hybrids-Paper-Statements:thm:hyb1-sound-full-1}{%
\isa{{\isasymlbrakk}\isaconst{full{\isacharunderscore}{\kern0pt}zf{\isacharunderscore}{\kern0pt}model}\ \isafree{mem}\ \isafree{memp}\ \isafree{mpair}\ \isafree{muni}\ \isafree{mpow}\ \isafree{mrep}\ \isafree{msep}\ \isafree{mch}\ \isafree{momg}{\isacharsemicolon}{\kern0pt}\ \isaconst{gtg{\isacharunderscore}{\kern0pt}axA}\ \isafree{mem}{\isasymrbrakk}\ {\isasymLongrightarrow}\ {\isasymnot}\ \isaconst{gtg{\isacharunderscore}{\kern0pt}ent}\ \isaconst{UNIV}\ \isaconst{TwA}\ {\isacharbraceleft}{\kern0pt}{\isacharbar}{\kern0pt}{\isacharbar}{\kern0pt}{\isacharbraceright}{\kern0pt}\ {\isacharparenleft}{\kern0pt}\isactrlbold {\isadigit{0}}\ \isactrlbold {\isacharequal}{\kern0pt}\ \isactrlbold {\isadigit{1}}{\isacharparenright}{\kern0pt}\isasep\isanewline%
}%
\SNIP{Hybrids-Paper-Statements:thm:hyb1-sound-full-2}{%
{\isasymlbrakk}\isaconst{full{\isacharunderscore}{\kern0pt}zf{\isacharunderscore}{\kern0pt}model}\ \isafree{mem}\ \isafree{memp}\ \isafree{mpair}\ \isafree{muni}\ \isafree{mpow}\ \isafree{mrep}\ \isafree{msep}\ \isafree{mch}\ \isafree{momg}{\isacharsemicolon}{\kern0pt}\ \isaconst{gtg{\isacharunderscore}{\kern0pt}axA}\ \isafree{mem}{\isacharsemicolon}{\kern0pt}\ \isaconst{gtg{\isacharunderscore}{\kern0pt}ent}\ \isaconst{UNIV}\ \isaconst{TwA}\ {\isacharbraceleft}{\kern0pt}{\isacharbar}{\kern0pt}{\isacharbar}{\kern0pt}{\isacharbraceright}{\kern0pt}\ \isavar{c}{\isacharsemicolon}{\kern0pt}\ \isaconst{wft}\ \isavar{c}{\isacharsemicolon}{\kern0pt}\ \isaconst{Syntax{\isacharunderscore}{\kern0pt}Term{\isachardot}{\kern0pt}closed}\ \isavar{c}{\isasymrbrakk}\ {\isasymLongrightarrow}\ \isaconst{omv}\ \isavar{c}\ {\isasymlbrace}\isaconst{True}{\isasymrbrace}}%
}%
\SNIP{Hybrids-Paper-Statements:context:gtg-modelA-0}{%
\isakeywordONE{context}\isamarkupfalse%
\ gtg{\isacharunderscore}{\kern0pt}modelA%
}%
\SNIP{Hybrids-Paper-Statements:thm:gtgA-arith-true-0}{%
\isakeywordONE{thm}\isamarkupfalse%
\ gtgA{\isacharunderscore}{\kern0pt}arith{\isacharunderscore}{\kern0pt}true%
\isanewline%
}%
\SNIP{Hybrids-Paper-Statements:thm:gtgA-arith-true-1}{%
\isa{{\isasymlbrakk}\isaconst{gzf{\isacharunderscore}{\kern0pt}evalO}\ \isafree{mem}\ \isafree{memp}\ \isafree{mpair}\ \isafree{muni}\ \isafree{mpow}\ \isafree{mrep}\ \isafree{msep}\ \isafree{momg}\ \isafree{mch}\ \isafree{gzh}\ \isafree{gzv}{\isacharsemicolon}{\kern0pt}\ \isaconst{gtg{\isacharunderscore}{\kern0pt}ent}\ \isavar{gp}\ \isavar{lv}\ {\isacharbraceleft}{\kern0pt}{\isacharbar}{\kern0pt}{\isacharbar}{\kern0pt}{\isacharbraceright}{\kern0pt}\ \isavar{c}{\isacharsemicolon}{\kern0pt}\ \isaconst{wft}\ \isavar{c}{\isacharsemicolon}{\kern0pt}\ \isaconst{Syntax{\isacharunderscore}{\kern0pt}Term{\isachardot}{\kern0pt}closed}\ \isavar{c}{\isasymrbrakk}\ {\isasymLongrightarrow}\ \isaconst{omv}\ \isavar{c}\ {\isasymlbrace}\isaconst{True}{\isasymrbrace}}%
}%
\SNIP{Hybrids-Paper-Statements:setup:bbcdf75848226829-0-0}{%
hps{\isacharunderscore}{\kern0pt}prefer\ {\isacharbrackleft}{\kern0pt}{\isachardoublequote}{\kern0pt}gma{\isacharunderscore}{\kern0pt}ex{\isacharunderscore}{\kern0pt}A{\isadigit{0}}{\isachardoublequote}{\kern0pt}{\isacharcomma}{\kern0pt}\ {\isachardoublequote}{\kern0pt}gpg{\isacharunderscore}{\kern0pt}ctl{\isacharunderscore}{\kern0pt}idf{\isachardoublequote}{\kern0pt}{\isacharcomma}{\kern0pt}\ {\isachardoublequote}{\kern0pt}gmd{\isacharunderscore}{\kern0pt}NN{\isachardoublequote}{\kern0pt}{\isacharbrackright}{\kern0pt}%
}%
\SNIP{Hybrids-Paper-Statements:setup:bbcdf75848226829-0}{%
\isakeywordONE{setup}\isamarkupfalse%
\ {\Cartouche{Hybrids-Paper-Statements:setup:bbcdf75848226829}{0}{0}}%
\endisatagML
{\isafoldML}%
\isadelimML
\endisadelimML
\isadelimdocument
\endisadelimdocument
\isatagdocument%
}%
\SNIP{Hybrids-Paper-Statements:thm:gmdIt-def-0}{%
\isakeywordONE{thm}\isamarkupfalse%
\ gmdIt{\isacharunderscore}{\kern0pt}def%
\isanewline%
}%
\SNIP{Hybrids-Paper-Statements:thm:gmdIt-def-1}{%
\isa{\isaconst{gmdIt}\ {\isacharequal}{\kern0pt}\ \isaconst{gmlLam}\ \isaconst{gmd{\isacharunderscore}{\kern0pt}C{\isadigit{2}}}\ {\isacharparenleft}{\kern0pt}\isaconst{gmlLam}\ \isaconst{gmlNat}\ {\isacharparenleft}{\kern0pt}\isaconst{gmlLam}\ \isaconst{gmd{\isacharunderscore}{\kern0pt}NN}\ {\isacharparenleft}{\kern0pt}\isaconst{gmlRec}\ \isaconst{gmd{\isacharunderscore}{\kern0pt}NN}\ {\isacharparenleft}{\kern0pt}\isaconst{gmlV}\ {\isadigit{0}}{\isacharparenright}{\kern0pt}\ {\isacharparenleft}{\kern0pt}\isaconst{gmlApp}\ {\isacharparenleft}{\kern0pt}\isaconst{gmlV}\ {\isadigit{4}}{\isacharparenright}{\kern0pt}\ {\isacharparenleft}{\kern0pt}\isaconst{gmlV}\ {\isadigit{0}}{\isacharparenright}{\kern0pt}{\isacharparenright}{\kern0pt}\ {\isacharparenleft}{\kern0pt}\isaconst{gmlV}\ {\isadigit{1}}{\isacharparenright}{\kern0pt}{\isacharparenright}{\kern0pt}{\isacharparenright}{\kern0pt}{\isacharparenright}{\kern0pt}}%
}%
\SNIP{Hybrids-Paper-Statements:thm:gmdT0-def-0}{%
\isakeywordONE{thm}\isamarkupfalse%
\ gmdT{\isadigit{0}}{\isacharunderscore}{\kern0pt}def%
\isanewline%
}%
\SNIP{Hybrids-Paper-Statements:thm:gmdT0-def-1}{%
\isa{\isaconst{gmdT{\isadigit{0}}}\ {\isacharequal}{\kern0pt}\ \isaconst{gmlLam}\ \isaconst{gmd{\isacharunderscore}{\kern0pt}NN}\ {\isacharparenleft}{\kern0pt}\isaconst{gmlLam}\ \isaconst{gmlNat}\ {\isacharparenleft}{\kern0pt}\isaconst{gmlSuc}\ {\isacharparenleft}{\kern0pt}\isaconst{gmlRec}\ \isaconst{gmlNat}\ {\isacharparenleft}{\kern0pt}\isaconst{gmlV}\ {\isadigit{0}}{\isacharparenright}{\kern0pt}\ {\isacharparenleft}{\kern0pt}\isaconst{gmlApp}\ {\isacharparenleft}{\kern0pt}\isaconst{gmlV}\ {\isadigit{3}}{\isacharparenright}{\kern0pt}\ {\isacharparenleft}{\kern0pt}\isaconst{gmlV}\ {\isadigit{0}}{\isacharparenright}{\kern0pt}{\isacharparenright}{\kern0pt}\ {\isacharparenleft}{\kern0pt}\isaconst{gmlSuc}\ {\isacharparenleft}{\kern0pt}\isaconst{gmlSuc}\ {\isacharparenleft}{\kern0pt}\isaconst{gmlV}\ {\isadigit{0}}{\isacharparenright}{\kern0pt}{\isacharparenright}{\kern0pt}{\isacharparenright}{\kern0pt}{\isacharparenright}{\kern0pt}{\isacharparenright}{\kern0pt}{\isacharparenright}{\kern0pt}}%
}%
\SNIP{Hybrids-Paper-Statements:thm:gmdSt-def-0}{%
\isakeywordONE{thm}\isamarkupfalse%
\ gmdSt{\isacharunderscore}{\kern0pt}def%
\isanewline%
}%
\SNIP{Hybrids-Paper-Statements:thm:gmdSt-def-1}{%
\isa{\isaconst{gmdSt}\ {\isacharequal}{\kern0pt}\ \isaconst{gmlLam}\ \isaconst{gmd{\isacharunderscore}{\kern0pt}NN}\ {\isacharparenleft}{\kern0pt}\isaconst{gmlLam}\ \isaconst{gmlNat}\ {\isacharparenleft}{\kern0pt}\isaconst{gmd{\isacharunderscore}{\kern0pt}I{\isadigit{4}}}\ {\isacharparenleft}{\kern0pt}\isaconst{gmlV}\ {\isadigit{2}}{\isacharparenright}{\kern0pt}\ {\isacharparenleft}{\kern0pt}\isaconst{gmlSuc}\ {\isacharparenleft}{\kern0pt}\isaconst{gmlV}\ {\isadigit{0}}{\isacharparenright}{\kern0pt}{\isacharparenright}{\kern0pt}\ {\isacharparenleft}{\kern0pt}\isaconst{gmlV}\ {\isadigit{1}}{\isacharparenright}{\kern0pt}\ {\isacharparenleft}{\kern0pt}\isaconst{gmlV}\ {\isadigit{0}}{\isacharparenright}{\kern0pt}{\isacharparenright}{\kern0pt}{\isacharparenright}{\kern0pt}}%
}%
\SNIP{Hybrids-Paper-Statements:thm:gmdSucc-def-0}{%
\isakeywordONE{thm}\isamarkupfalse%
\ gmdSucc{\isacharunderscore}{\kern0pt}def%
\isanewline%
}%
\SNIP{Hybrids-Paper-Statements:thm:gmdSucc-def-1}{%
\isa{\isaconst{gmdSucc}\ {\isacharequal}{\kern0pt}\ \isaconst{gma{\isacharunderscore}{\kern0pt}ex{\isacharunderscore}{\kern0pt}sc}}%
}%
\SNIP{Hybrids-Paper-Statements:thm:gmd-Lev-def-0}{%
\isakeywordONE{thm}\isamarkupfalse%
\ gmd{\isacharunderscore}{\kern0pt}Lev{\isacharunderscore}{\kern0pt}def%
\isanewline%
}%
\SNIP{Hybrids-Paper-Statements:thm:gmd-Lev-def-1}{%
\isa{\isaconst{gmd{\isacharunderscore}{\kern0pt}Lev}\ \isavar{n}\ {\isacharequal}{\kern0pt}\ \isaconst{gmlRec}\ \isaconst{gmd{\isacharunderscore}{\kern0pt}C{\isadigit{2}}}\ \isaconst{gmdT{\isadigit{0}}}\ \isaconst{gmdSt}\ \isavar{n}}%
}%
\SNIP{Hybrids-Paper-Statements:thm:gmdD-def-0}{%
\isakeywordONE{thm}\isamarkupfalse%
\ gmdD{\isacharunderscore}{\kern0pt}def%
\isanewline%
}%
\SNIP{Hybrids-Paper-Statements:thm:gmdD-def-1}{%
\isa{\isaconst{gmdD}\ {\isacharequal}{\kern0pt}\ \isaconst{gmlLam}\ \isaconst{gmlNat}\ {\isacharparenleft}{\kern0pt}\isaconst{gmd{\isacharunderscore}{\kern0pt}I{\isadigit{4}}}\ {\isacharparenleft}{\kern0pt}\isaconst{gmd{\isacharunderscore}{\kern0pt}Lev}\ {\isacharparenleft}{\kern0pt}\isaconst{gmlSuc}\ {\isacharparenleft}{\kern0pt}\isaconst{gmlV}\ {\isadigit{0}}{\isacharparenright}{\kern0pt}{\isacharparenright}{\kern0pt}{\isacharparenright}{\kern0pt}\ {\isacharparenleft}{\kern0pt}\isaconst{gmlSuc}\ {\isacharparenleft}{\kern0pt}\isaconst{gmlV}\ {\isadigit{0}}{\isacharparenright}{\kern0pt}{\isacharparenright}{\kern0pt}\ \isaconst{gmdSucc}\ {\isacharparenleft}{\kern0pt}\isaconst{gmlV}\ {\isadigit{0}}{\isacharparenright}{\kern0pt}{\isacharparenright}{\kern0pt}}%
}%
\SNIP{Hybrids-Paper-Statements:thm:gmd-D-der-0}{%
\isakeywordONE{thm}\isamarkupfalse%
\ gmd{\isacharunderscore}{\kern0pt}D{\isacharunderscore}{\kern0pt}der%
\isanewline%
}%
\SNIP{Hybrids-Paper-Statements:thm:gmd-D-der-1}{%
\isa{\isaconst{gml{\isacharunderscore}{\kern0pt}der}\ {\isacharparenleft}{\kern0pt}\isaconst{JEl}\ {\isacharbrackleft}{\kern0pt}{\isacharbrackright}{\kern0pt}\ \isaconst{gmdD}\ \isaconst{gmd{\isacharunderscore}{\kern0pt}NN}{\isacharparenright}{\kern0pt}}%
}%
\SNIP{Hybrids-Paper-Statements:context:rga+6-0}{%
\isakeywordONE{context}\isamarkupfalse%
\ rga%
}%
\SNIP{Hybrids-Paper-Statements:thm:gmd-D-eq-0}{%
\isakeywordONE{thm}\isamarkupfalse%
\ gmd{\isacharunderscore}{\kern0pt}D{\isacharunderscore}{\kern0pt}eq%
\isanewline%
}%
\SNIP{Hybrids-Paper-Statements:thm:gmd-D-eq-1}{%
\isa{\isaconst{gml{\isacharunderscore}{\kern0pt}der}\ {\isacharparenleft}{\kern0pt}\isaconst{JElEq}\ {\isacharbrackleft}{\kern0pt}{\isacharbrackright}{\kern0pt}\ {\isacharparenleft}{\kern0pt}\isaconst{gmlApp}\ \isaconst{gmdD}\ {\isacharparenleft}{\kern0pt}\isaconst{gmd{\isacharunderscore}{\kern0pt}num}\ \isavar{m}{\isacharparenright}{\kern0pt}{\isacharparenright}{\kern0pt}\ {\isacharparenleft}{\kern0pt}\isaconst{gmd{\isacharunderscore}{\kern0pt}num}\ {\isacharparenleft}{\kern0pt}\isaconst{fgwD}\ \isavar{m}{\isacharparenright}{\kern0pt}{\isacharparenright}{\kern0pt}\ \isaconst{gmlNat}{\isacharparenright}{\kern0pt}}%
}%
\SNIP{Hybrids-Paper-Statements:thm:gmd-D-tm-0}{%
\isakeywordONE{thm}\isamarkupfalse%
\ gmd{\isacharunderscore}{\kern0pt}D{\isacharunderscore}{\kern0pt}tm%
\isanewline%
}%
\SNIP{Hybrids-Paper-Statements:thm:gmd-D-tm-1}{%
\isa{\isaconst{gtm{\isacharunderscore}{\kern0pt}gnv}\ {\isacharparenleft}{\kern0pt}\isaconst{gmlApp}\ \isaconst{gmdD}\ {\isacharparenleft}{\kern0pt}\isaconst{gtm{\isacharunderscore}{\kern0pt}num}\ \isavar{m}{\isacharparenright}{\kern0pt}{\isacharparenright}{\kern0pt}\ {\isacharparenleft}{\kern0pt}\isaconst{fgwD}\ \isavar{m}{\isacharparenright}{\kern0pt}}%
}%
\SNIP{Hybrids-Paper-Statements:thm:gmd-D-red-0}{%
\isakeywordONE{thm}\isamarkupfalse%
\ gmd{\isacharunderscore}{\kern0pt}D{\isacharunderscore}{\kern0pt}red%
\isanewline%
}%
\SNIP{Hybrids-Paper-Statements:thm:gmd-D-red-1}{%
\isa{\isaconst{gtm{\isacharunderscore}{\kern0pt}gstS}\isactrlsup {\isacharasterisk}{\kern0pt}\isactrlsup {\isacharasterisk}{\kern0pt}\ {\isacharparenleft}{\kern0pt}\isaconst{gmlApp}\ \isaconst{gmdD}\ {\isacharparenleft}{\kern0pt}\isaconst{gtm{\isacharunderscore}{\kern0pt}num}\ \isavar{m}{\isacharparenright}{\kern0pt}{\isacharparenright}{\kern0pt}\ {\isacharparenleft}{\kern0pt}\isaconst{gtm{\isacharunderscore}{\kern0pt}num}\ {\isacharparenleft}{\kern0pt}\isaconst{fgwD}\ \isavar{m}{\isacharparenright}{\kern0pt}{\isacharparenright}{\kern0pt}}%
}%
\SNIP{Hybrids-Paper-Statements:thm:gmd-inst-0}{%
\isakeywordONE{thm}\isamarkupfalse%
\ gmd{\isacharunderscore}{\kern0pt}inst%
\isanewline%
}%
\SNIP{Hybrids-Paper-Statements:thm:gmd-inst-1}{%
\isa{{\isasymemptyset}\ {\isasymturnstile}\ \isaconst{dper}\ \isaconst{DN}\ {\isacharparenleft}{\kern0pt}\isaconst{cmApp}\ {\isacharparenleft}{\kern0pt}\isaconst{gmkC}\ {\isacharparenleft}{\kern0pt}\isaconst{gms{\isacharunderscore}{\kern0pt}erO}\ \isaconst{gmdD}{\isacharparenright}{\kern0pt}\ {\isacharbrackleft}{\kern0pt}{\isacharbrackright}{\kern0pt}{\isacharparenright}{\kern0pt}\ {\isacharparenleft}{\kern0pt}\isaconst{cmNum}\ {\isacharparenleft}{\kern0pt}\isactrlbold n\isavar{m}{\isacharparenright}{\kern0pt}{\isacharparenright}{\kern0pt}{\isacharparenright}{\kern0pt}\ {\isacharparenleft}{\kern0pt}\isaconst{cmApp}\ {\isacharparenleft}{\kern0pt}\isaconst{gmkC}\ {\isacharparenleft}{\kern0pt}\isaconst{gms{\isacharunderscore}{\kern0pt}erO}\ \isaconst{gmdD}{\isacharparenright}{\kern0pt}\ {\isacharbrackleft}{\kern0pt}{\isacharbrackright}{\kern0pt}{\isacharparenright}{\kern0pt}\ {\isacharparenleft}{\kern0pt}\isaconst{cmNum}\ {\isacharparenleft}{\kern0pt}\isactrlbold n\isavar{m}{\isacharparenright}{\kern0pt}{\isacharparenright}{\kern0pt}{\isacharparenright}{\kern0pt}}%
}%
\SNIP{Hybrids-Paper-Statements:thm:gmd-true-0}{%
\isakeywordONE{thm}\isamarkupfalse%
\ gmd{\isacharunderscore}{\kern0pt}true%
\isanewline%
}%
\SNIP{Hybrids-Paper-Statements:thm:gmd-true-1}{%
\isa{\isaconst{omv}\ {\isacharparenleft}{\kern0pt}\isactrlbold A\ \isactrlbold {\isasymcdot}\ {\isacharparenleft}{\kern0pt}\isactrlbold {\isasymlambda}\isaconst{dper}\ \isaconst{DN}\ {\isacharparenleft}{\kern0pt}\isaconst{cmApp}\ {\isacharparenleft}{\kern0pt}\isaconst{gmkC}\ {\isacharparenleft}{\kern0pt}\isaconst{gms{\isacharunderscore}{\kern0pt}erO}\ \isaconst{gmdD}{\isacharparenright}{\kern0pt}\ {\isacharbrackleft}{\kern0pt}{\isacharbrackright}{\kern0pt}{\isacharparenright}{\kern0pt}\ {\isacharparenleft}{\kern0pt}\isaconst{cmNum}\ \isactrlbold v\isactrlsub {\isadigit{0}}{\isacharparenright}{\kern0pt}{\isacharparenright}{\kern0pt}\ {\isacharparenleft}{\kern0pt}\isaconst{cmApp}\ {\isacharparenleft}{\kern0pt}\isaconst{gmkC}\ {\isacharparenleft}{\kern0pt}\isaconst{gms{\isacharunderscore}{\kern0pt}erO}\ \isaconst{gmdD}{\isacharparenright}{\kern0pt}\ {\isacharbrackleft}{\kern0pt}{\isacharbrackright}{\kern0pt}{\isacharparenright}{\kern0pt}\ {\isacharparenleft}{\kern0pt}\isaconst{cmNum}\ \isactrlbold v\isactrlsub {\isadigit{0}}{\isacharparenright}{\kern0pt}{\isacharparenright}{\kern0pt}{\isacharparenright}{\kern0pt}{\isacharparenright}{\kern0pt}\ {\isasymlbrace}\isaconst{True}{\isasymrbrace}}%
}%
\SNIP{Hybrids-Paper-Statements:thm:gmd-codeval-0}{%
\isakeywordONE{thm}\isamarkupfalse%
\ gmd{\isacharunderscore}{\kern0pt}codeval%
\isanewline%
}%
\SNIP{Hybrids-Paper-Statements:thm:gmd-codeval-1}{%
\isa{{\isasymemptyset}\ {\isasymturnstile}\ \isaconst{cmVal}\ {\isacharparenleft}{\kern0pt}\isaconst{cmApp}\ {\isacharparenleft}{\kern0pt}\isaconst{gmkC}\ {\isacharparenleft}{\kern0pt}\isaconst{gms{\isacharunderscore}{\kern0pt}erO}\ \isaconst{gmdD}{\isacharparenright}{\kern0pt}\ {\isacharbrackleft}{\kern0pt}{\isacharbrackright}{\kern0pt}{\isacharparenright}{\kern0pt}\ {\isacharparenleft}{\kern0pt}\isaconst{cmNum}\ {\isacharparenleft}{\kern0pt}\isactrlbold n\isavar{m}{\isacharparenright}{\kern0pt}{\isacharparenright}{\kern0pt}{\isacharparenright}{\kern0pt}\ {\isacharparenleft}{\kern0pt}\isactrlbold n\isaconst{fgwD}\ \isavar{m}{\isacharparenright}{\kern0pt}}%
}%
\SNIP{Hybrids-Paper-Statements:thm:gmd-codeval-any-0}{%
\isakeywordONE{thm}\isamarkupfalse%
\ gmd{\isacharunderscore}{\kern0pt}codeval{\isacharunderscore}{\kern0pt}any%
\isanewline%
}%
\SNIP{Hybrids-Paper-Statements:thm:gmd-codeval-any-1}{%
\isa{{\isasymlbrakk}\isaconst{gml{\isacharunderscore}{\kern0pt}der}\ {\isacharparenleft}{\kern0pt}\isaconst{JEl}\ {\isacharbrackleft}{\kern0pt}{\isacharbrackright}{\kern0pt}\ \isavar{f}\ \isaconst{gmd{\isacharunderscore}{\kern0pt}NN}{\isacharparenright}{\kern0pt}{\isacharsemicolon}{\kern0pt}\ \isaconst{gml{\isacharunderscore}{\kern0pt}der}\ {\isacharparenleft}{\kern0pt}\isaconst{JElEq}\ {\isacharbrackleft}{\kern0pt}{\isacharbrackright}{\kern0pt}\ {\isacharparenleft}{\kern0pt}\isaconst{gmlApp}\ \isavar{f}\ {\isacharparenleft}{\kern0pt}\isaconst{gmd{\isacharunderscore}{\kern0pt}num}\ \isavar{m}{\isacharparenright}{\kern0pt}{\isacharparenright}{\kern0pt}\ {\isacharparenleft}{\kern0pt}\isaconst{gmd{\isacharunderscore}{\kern0pt}num}\ \isavar{n}{\isacharparenright}{\kern0pt}\ \isaconst{gmlNat}{\isacharparenright}{\kern0pt}{\isasymrbrakk}\ {\isasymLongrightarrow}\ {\isasymemptyset}\ {\isasymturnstile}\ \isaconst{cmVal}\ {\isacharparenleft}{\kern0pt}\isaconst{cmApp}\ {\isacharparenleft}{\kern0pt}\isaconst{gmkC}\ {\isacharparenleft}{\kern0pt}\isaconst{gms{\isacharunderscore}{\kern0pt}erO}\ \isavar{f}{\isacharparenright}{\kern0pt}\ {\isacharbrackleft}{\kern0pt}{\isacharbrackright}{\kern0pt}{\isacharparenright}{\kern0pt}\ {\isacharparenleft}{\kern0pt}\isaconst{cmNum}\ {\isacharparenleft}{\kern0pt}\isactrlbold n\isavar{m}{\isacharparenright}{\kern0pt}{\isacharparenright}{\kern0pt}{\isacharparenright}{\kern0pt}\ {\isacharparenleft}{\kern0pt}\isactrlbold n\isavar{n}{\isacharparenright}{\kern0pt}}%
}%
\SNIP{Hybrids-Paper-Statements:thm:gmd-tot-closed-0}{%
\isakeywordONE{thm}\isamarkupfalse%
\ gmd{\isacharunderscore}{\kern0pt}tot{\isacharunderscore}{\kern0pt}closed%
\isanewline%
}%
\SNIP{Hybrids-Paper-Statements:thm:gmd-tot-closed-1}{%
\isa{\isaconst{Syntax{\isacharunderscore}{\kern0pt}Term{\isachardot}{\kern0pt}closed}\ {\isacharparenleft}{\kern0pt}\isactrlbold A\ \isactrlbold {\isasymcdot}\ {\isacharparenleft}{\kern0pt}\isactrlbold {\isasymlambda}\isaconst{dper}\ \isaconst{DN}\ {\isacharparenleft}{\kern0pt}\isaconst{cmApp}\ {\isacharparenleft}{\kern0pt}\isaconst{gmkC}\ \isavar{t}\ {\isacharbrackleft}{\kern0pt}{\isacharbrackright}{\kern0pt}{\isacharparenright}{\kern0pt}\ {\isacharparenleft}{\kern0pt}\isaconst{cmNum}\ \isactrlbold v\isactrlsub {\isadigit{0}}{\isacharparenright}{\kern0pt}{\isacharparenright}{\kern0pt}\ {\isacharparenleft}{\kern0pt}\isaconst{cmApp}\ {\isacharparenleft}{\kern0pt}\isaconst{gmkC}\ \isavar{t}\ {\isacharbrackleft}{\kern0pt}{\isacharbrackright}{\kern0pt}{\isacharparenright}{\kern0pt}\ {\isacharparenleft}{\kern0pt}\isaconst{cmNum}\ \isactrlbold v\isactrlsub {\isadigit{0}}{\isacharparenright}{\kern0pt}{\isacharparenright}{\kern0pt}{\isacharparenright}{\kern0pt}{\isacharparenright}{\kern0pt}}%
}%
\SNIP{Hybrids-Paper-Statements:thm:gmd-not-tot-0}{%
\isakeywordONE{thm}\isamarkupfalse%
\ gmd{\isacharunderscore}{\kern0pt}not{\isacharunderscore}{\kern0pt}tot%
\isanewline%
}%
\SNIP{Hybrids-Paper-Statements:thm:gmd-not-tot-1}{%
\isa{{\isasymnot}\ {\isasymemptyset}\ {\isasymturnstile}\ \isactrlbold A\ \isactrlbold {\isasymcdot}\ {\isacharparenleft}{\kern0pt}\isactrlbold {\isasymlambda}\isaconst{dper}\ \isaconst{DN}\ {\isacharparenleft}{\kern0pt}\isaconst{cmApp}\ {\isacharparenleft}{\kern0pt}\isaconst{gmkC}\ {\isacharparenleft}{\kern0pt}\isaconst{gms{\isacharunderscore}{\kern0pt}erO}\ \isaconst{gmdD}{\isacharparenright}{\kern0pt}\ {\isacharbrackleft}{\kern0pt}{\isacharbrackright}{\kern0pt}{\isacharparenright}{\kern0pt}\ {\isacharparenleft}{\kern0pt}\isaconst{cmNum}\ \isactrlbold v\isactrlsub {\isadigit{0}}{\isacharparenright}{\kern0pt}{\isacharparenright}{\kern0pt}\ {\isacharparenleft}{\kern0pt}\isaconst{cmApp}\ {\isacharparenleft}{\kern0pt}\isaconst{gmkC}\ {\isacharparenleft}{\kern0pt}\isaconst{gms{\isacharunderscore}{\kern0pt}erO}\ \isaconst{gmdD}{\isacharparenright}{\kern0pt}\ {\isacharbrackleft}{\kern0pt}{\isacharbrackright}{\kern0pt}{\isacharparenright}{\kern0pt}\ {\isacharparenleft}{\kern0pt}\isaconst{cmNum}\ \isactrlbold v\isactrlsub {\isadigit{0}}{\isacharparenright}{\kern0pt}{\isacharparenright}{\kern0pt}{\isacharparenright}{\kern0pt}}%
}%
\SNIP{Hybrids-Paper-Statements:thm:gmd-not-tot-any-0}{%
\isakeywordONE{thm}\isamarkupfalse%
\ gmd{\isacharunderscore}{\kern0pt}not{\isacharunderscore}{\kern0pt}tot{\isacharunderscore}{\kern0pt}any%
\isanewline%
}%
\SNIP{Hybrids-Paper-Statements:thm:gmd-not-tot-any-1}{%
\isa{{\isasymlbrakk}\isaconst{gml{\isacharunderscore}{\kern0pt}der}\ {\isacharparenleft}{\kern0pt}\isaconst{JEl}\ {\isacharbrackleft}{\kern0pt}{\isacharbrackright}{\kern0pt}\ \isavar{f}\ \isaconst{gmd{\isacharunderscore}{\kern0pt}NN}{\isacharparenright}{\kern0pt}{\isacharsemicolon}{\kern0pt}\ {\isasymAnd}\isabound{m}{\isachardot}{\kern0pt}\ \isaconst{gml{\isacharunderscore}{\kern0pt}der}\ {\isacharparenleft}{\kern0pt}\isaconst{JElEq}\ {\isacharbrackleft}{\kern0pt}{\isacharbrackright}{\kern0pt}\ {\isacharparenleft}{\kern0pt}\isaconst{gmlApp}\ \isavar{f}\ {\isacharparenleft}{\kern0pt}\isaconst{gmd{\isacharunderscore}{\kern0pt}num}\ \isabound{m}{\isacharparenright}{\kern0pt}{\isacharparenright}{\kern0pt}\ {\isacharparenleft}{\kern0pt}\isaconst{gmd{\isacharunderscore}{\kern0pt}num}\ {\isacharparenleft}{\kern0pt}\isaconst{fgwD}\ \isabound{m}{\isacharparenright}{\kern0pt}{\isacharparenright}{\kern0pt}\ \isaconst{gmlNat}{\isacharparenright}{\kern0pt}{\isasymrbrakk}\ {\isasymLongrightarrow}\ {\isasymnot}\ {\isasymemptyset}\ {\isasymturnstile}\ \isactrlbold A\ \isactrlbold {\isasymcdot}\ {\isacharparenleft}{\kern0pt}\isactrlbold {\isasymlambda}\isaconst{dper}\ \isaconst{DN}\ {\isacharparenleft}{\kern0pt}\isaconst{cmApp}\ {\isacharparenleft}{\kern0pt}\isaconst{gmkC}\ {\isacharparenleft}{\kern0pt}\isaconst{gms{\isacharunderscore}{\kern0pt}erO}\ \isavar{f}{\isacharparenright}{\kern0pt}\ {\isacharbrackleft}{\kern0pt}{\isacharbrackright}{\kern0pt}{\isacharparenright}{\kern0pt}\ {\isacharparenleft}{\kern0pt}\isaconst{cmNum}\ \isactrlbold v\isactrlsub {\isadigit{0}}{\isacharparenright}{\kern0pt}{\isacharparenright}{\kern0pt}\ {\isacharparenleft}{\kern0pt}\isaconst{cmApp}\ {\isacharparenleft}{\kern0pt}\isaconst{gmkC}\ {\isacharparenleft}{\kern0pt}\isaconst{gms{\isacharunderscore}{\kern0pt}erO}\ \isavar{f}{\isacharparenright}{\kern0pt}\ {\isacharbrackleft}{\kern0pt}{\isacharbrackright}{\kern0pt}{\isacharparenright}{\kern0pt}\ {\isacharparenleft}{\kern0pt}\isaconst{cmNum}\ \isactrlbold v\isactrlsub {\isadigit{0}}{\isacharparenright}{\kern0pt}{\isacharparenright}{\kern0pt}{\isacharparenright}{\kern0pt}}%
}%
\SNIP{Hybrids-Paper-Statements:thm:gmd-host-tot-0}{%
\isakeywordONE{thm}\isamarkupfalse%
\ gmd{\isacharunderscore}{\kern0pt}host{\isacharunderscore}{\kern0pt}tot%
\isanewline%
}%
\SNIP{Hybrids-Paper-Statements:thm:gmd-host-tot-1}{%
\isa{\isaconst{grk{\isacharunderscore}{\kern0pt}ent}\ {\isasymemptyset}\ {\isacharparenleft}{\kern0pt}\isactrlbold A\ \isactrlbold {\isasymcdot}\ {\isacharparenleft}{\kern0pt}\isactrlbold {\isasymlambda}\isaconst{dper}\ \isaconst{DN}\ {\isacharparenleft}{\kern0pt}\isaconst{cmApp}\ {\isacharparenleft}{\kern0pt}\isaconst{gmkC}\ {\isacharparenleft}{\kern0pt}\isaconst{gms{\isacharunderscore}{\kern0pt}erO}\ \isaconst{gmdD}{\isacharparenright}{\kern0pt}\ {\isacharbrackleft}{\kern0pt}{\isacharbrackright}{\kern0pt}{\isacharparenright}{\kern0pt}\ {\isacharparenleft}{\kern0pt}\isaconst{cmNum}\ \isactrlbold v\isactrlsub {\isadigit{0}}{\isacharparenright}{\kern0pt}{\isacharparenright}{\kern0pt}\ {\isacharparenleft}{\kern0pt}\isaconst{cmApp}\ {\isacharparenleft}{\kern0pt}\isaconst{gmkC}\ {\isacharparenleft}{\kern0pt}\isaconst{gms{\isacharunderscore}{\kern0pt}erO}\ \isaconst{gmdD}{\isacharparenright}{\kern0pt}\ {\isacharbrackleft}{\kern0pt}{\isacharbrackright}{\kern0pt}{\isacharparenright}{\kern0pt}\ {\isacharparenleft}{\kern0pt}\isaconst{cmNum}\ \isactrlbold v\isactrlsub {\isadigit{0}}{\isacharparenright}{\kern0pt}{\isacharparenright}{\kern0pt}{\isacharparenright}{\kern0pt}{\isacharparenright}{\kern0pt}}%
}%
\SNIP{Hybrids-Paper-Statements:thm:gmd-not-conservative-0}{%
\isakeywordONE{thm}\isamarkupfalse%
\ gmd{\isacharunderscore}{\kern0pt}not{\isacharunderscore}{\kern0pt}conservative%
\isanewline%
}%
\SNIP{Hybrids-Paper-Statements:thm:gmd-not-conservative-1}{%
\isa{{\isasymexists}\isabound{{\isasymphi}}{\isachardot}{\kern0pt}\ \isaconst{wft}\ \isabound{{\isasymphi}}\ {\isasymand}\ \isaconst{Syntax{\isacharunderscore}{\kern0pt}Term{\isachardot}{\kern0pt}closed}\ \isabound{{\isasymphi}}\ {\isasymand}\ \isaconst{grk{\isacharunderscore}{\kern0pt}ent}\ {\isasymemptyset}\ \isabound{{\isasymphi}}\ {\isasymand}\ {\isasymnot}\ {\isasymemptyset}\ {\isasymturnstile}\ \isabound{{\isasymphi}}}%
}%
\SNIP{Hybrids-Paper-Statements:thm:gmd-not-all-fun-0}{%
\isakeywordONE{thm}\isamarkupfalse%
\ gmd{\isacharunderscore}{\kern0pt}not{\isacharunderscore}{\kern0pt}all{\isacharunderscore}{\kern0pt}fun%
\isanewline%
}%
\SNIP{Hybrids-Paper-Statements:thm:gmd-not-all-fun-1}{%
\isa{{\isasymnot}\ {\isacharparenleft}{\kern0pt}{\isasymforall}\isabound{f}{\isachardot}{\kern0pt}\ \isaconst{gml{\isacharunderscore}{\kern0pt}der}\ {\isacharparenleft}{\kern0pt}\isaconst{JEl}\ {\isacharbrackleft}{\kern0pt}{\isacharbrackright}{\kern0pt}\ \isabound{f}\ \isaconst{gmd{\isacharunderscore}{\kern0pt}NN}{\isacharparenright}{\kern0pt}\ {\isasymlongrightarrow}\ {\isasymemptyset}\ {\isasymturnstile}\ \isactrlbold A\ \isactrlbold {\isasymcdot}\ {\isacharparenleft}{\kern0pt}\isactrlbold {\isasymlambda}\isaconst{dper}\ \isaconst{DN}\ {\isacharparenleft}{\kern0pt}\isaconst{cmApp}\ {\isacharparenleft}{\kern0pt}\isaconst{gmkC}\ {\isacharparenleft}{\kern0pt}\isaconst{gms{\isacharunderscore}{\kern0pt}erO}\ \isabound{f}{\isacharparenright}{\kern0pt}\ {\isacharbrackleft}{\kern0pt}{\isacharbrackright}{\kern0pt}{\isacharparenright}{\kern0pt}\ {\isacharparenleft}{\kern0pt}\isaconst{cmNum}\ \isactrlbold v\isactrlsub {\isadigit{0}}{\isacharparenright}{\kern0pt}{\isacharparenright}{\kern0pt}\ {\isacharparenleft}{\kern0pt}\isaconst{cmApp}\ {\isacharparenleft}{\kern0pt}\isaconst{gmkC}\ {\isacharparenleft}{\kern0pt}\isaconst{gms{\isacharunderscore}{\kern0pt}erO}\ \isabound{f}{\isacharparenright}{\kern0pt}\ {\isacharbrackleft}{\kern0pt}{\isacharbrackright}{\kern0pt}{\isacharparenright}{\kern0pt}\ {\isacharparenleft}{\kern0pt}\isaconst{cmNum}\ \isactrlbold v\isactrlsub {\isadigit{0}}{\isacharparenright}{\kern0pt}{\isacharparenright}{\kern0pt}{\isacharparenright}{\kern0pt}{\isacharparenright}{\kern0pt}}%
}%
\SNIP{Hybrids-Paper-Statements:thm:gmd-not-pos-0}{%
\isakeywordONE{thm}\isamarkupfalse%
\ gmd{\isacharunderscore}{\kern0pt}not{\isacharunderscore}{\kern0pt}pos%
\isanewline%
}%
\SNIP{Hybrids-Paper-Statements:thm:gmd-not-pos-1}{%
\isa{{\isasymnot}\ \isaconst{gml{\isacharunderscore}{\kern0pt}derP}\ {\isacharparenleft}{\kern0pt}\isaconst{JEl}\ {\isacharbrackleft}{\kern0pt}{\isacharbrackright}{\kern0pt}\ \isaconst{gmdD}\ \isaconst{gmd{\isacharunderscore}{\kern0pt}NN}{\isacharparenright}{\kern0pt}}%
}%
\SNIP{Hybrids-Paper-Statements:thm:gmd-not-pos-any-0}{%
\isakeywordONE{thm}\isamarkupfalse%
\ gmd{\isacharunderscore}{\kern0pt}not{\isacharunderscore}{\kern0pt}pos{\isacharunderscore}{\kern0pt}any%
\isanewline%
}%
\SNIP{Hybrids-Paper-Statements:thm:gmd-not-pos-any-1}{%
\isa{{\isasymlbrakk}\isaconst{gml{\isacharunderscore}{\kern0pt}der}\ {\isacharparenleft}{\kern0pt}\isaconst{JEl}\ {\isacharbrackleft}{\kern0pt}{\isacharbrackright}{\kern0pt}\ \isavar{f}\ \isaconst{gmd{\isacharunderscore}{\kern0pt}NN}{\isacharparenright}{\kern0pt}{\isacharsemicolon}{\kern0pt}\ {\isasymAnd}\isabound{m}{\isachardot}{\kern0pt}\ \isaconst{gml{\isacharunderscore}{\kern0pt}der}\ {\isacharparenleft}{\kern0pt}\isaconst{JElEq}\ {\isacharbrackleft}{\kern0pt}{\isacharbrackright}{\kern0pt}\ {\isacharparenleft}{\kern0pt}\isaconst{gmlApp}\ \isavar{f}\ {\isacharparenleft}{\kern0pt}\isaconst{gmd{\isacharunderscore}{\kern0pt}num}\ \isabound{m}{\isacharparenright}{\kern0pt}{\isacharparenright}{\kern0pt}\ {\isacharparenleft}{\kern0pt}\isaconst{gmd{\isacharunderscore}{\kern0pt}num}\ {\isacharparenleft}{\kern0pt}\isaconst{fgwD}\ \isabound{m}{\isacharparenright}{\kern0pt}{\isacharparenright}{\kern0pt}\ \isaconst{gmlNat}{\isacharparenright}{\kern0pt}{\isasymrbrakk}\ {\isasymLongrightarrow}\ {\isasymnot}\ \isaconst{gml{\isacharunderscore}{\kern0pt}derP}\ {\isacharparenleft}{\kern0pt}\isaconst{JEl}\ {\isacharbrackleft}{\kern0pt}{\isacharbrackright}{\kern0pt}\ \isavar{f}\ \isaconst{gmd{\isacharunderscore}{\kern0pt}NN}{\isacharparenright}{\kern0pt}}%
}%
\SNIP{Hybrids-Paper-Statements:thm:fgwD-def-0}{%
\isakeywordONE{thm}\isamarkupfalse%
\ fgwD{\isacharunderscore}{\kern0pt}def%
\isanewline%
}%
\SNIP{Hybrids-Paper-Statements:thm:fgwD-def-1}{%
\isa{\isaconst{fgwD}\ \isavar{m}\ {\isasymequiv}\ \isaconst{fgwF}\ {\isacharparenleft}{\kern0pt}\isaconst{vit}\ {\isacharparenleft}{\kern0pt}\isaconst{Suc}\ \isavar{m}{\isacharparenright}{\kern0pt}\ {\isacharparenleft}{\kern0pt}\isaconst{Suc}\ \isavar{m}{\isacharparenright}{\kern0pt}\ \isaconst{VZ}{\isacharparenright}{\kern0pt}\ \isavar{m}}%
}%
\SNIP{Hybrids-Paper-Statements:thm:fgw-D-not-tot-0}{%
\isakeywordONE{thm}\isamarkupfalse%
\ fgw{\isacharunderscore}{\kern0pt}D{\isacharunderscore}{\kern0pt}not{\isacharunderscore}{\kern0pt}tot%
\isanewline%
}%
\SNIP{Hybrids-Paper-Statements:thm:fgw-D-not-tot-1}{%
\isa{{\isasymnot}\ \isaconst{fgwTot}\ \isaconst{fgwD}}%
}%
\SNIP{Hybrids-Paper-Statements:thm:fgs-D-not-tot-0}{%
\isakeywordONE{thm}\isamarkupfalse%
\ fgs{\isacharunderscore}{\kern0pt}D{\isacharunderscore}{\kern0pt}not{\isacharunderscore}{\kern0pt}tot%
\isanewline%
}%
\SNIP{Hybrids-Paper-Statements:thm:fgs-D-not-tot-1}{%
\isa{{\isasymnot}\ {\isasymemptyset}\ {\isasymturnstile}\ \isactrlbold A\ \isactrlbold {\isasymcdot}\ {\isacharparenleft}{\kern0pt}\isactrlbold {\isasymlambda}{\isacharparenleft}{\kern0pt}\isaconst{fgsD}\ \isactrlbold {\isasymcdot}\ \isactrlbold v\isactrlsub {\isadigit{0}}\ \isactrlbold N{\isacharparenright}{\kern0pt}{\isacharparenright}{\kern0pt}}%
}%
\SNIP{Hybrids-Paper-Statements:thm:fgw-D-dom-0}{%
\isakeywordONE{thm}\isamarkupfalse%
\ fgw{\isacharunderscore}{\kern0pt}D{\isacharunderscore}{\kern0pt}dom%
\isanewline%
}%
\SNIP{Hybrids-Paper-Statements:thm:fgw-D-dom-1}{%
\isa{\isaconst{max}\ \isavar{j}\ \isavar{L}\ {\isasymle}\ \isavar{m}\ {\isasymLongrightarrow}\ \isaconst{fgwF}\ {\isacharparenleft}{\kern0pt}\isaconst{vit}\ \isavar{j}\ \isavar{L}\ \isaconst{VZ}{\isacharparenright}{\kern0pt}\ \isavar{m}\ {\isacharless}{\kern0pt}\ \isaconst{fgwD}\ \isavar{m}}%
}%
\SNIP{Hybrids-Paper-Statements:thm:fgw-pi2-bound-vit-0}{%
\isakeywordONE{thm}\isamarkupfalse%
\ fgw{\isacharunderscore}{\kern0pt}pi{\isadigit{2}}{\isacharunderscore}{\kern0pt}bound{\isacharunderscore}{\kern0pt}vit%
\isanewline%
}%
\SNIP{Hybrids-Paper-Statements:thm:fgw-pi2-bound-vit-1}{%
\isa{{\isasymemptyset}\ {\isasymturnstile}\ \isactrlbold A\ \isactrlbold {\isasymcdot}\ {\isacharparenleft}{\kern0pt}\isactrlbold {\isasymlambda}{\isacharparenleft}{\kern0pt}\isactrlbold {\isasymnot}\isactrlbold A\ \isactrlbold {\isasymcdot}\ \isavar{w}{\isacharparenright}{\kern0pt}{\isacharparenright}{\kern0pt}\ {\isasymLongrightarrow}\ {\isasymexists}\isabound{j}\ \isabound{L}{\isachardot}{\kern0pt}\ {\isasymforall}\isabound{m}{\isachardot}{\kern0pt}\ {\isasymexists}\isabound{v}{\isasymle}\isaconst{fgwF}\ {\isacharparenleft}{\kern0pt}\isaconst{vit}\ \isabound{j}\ \isabound{L}\ \isaconst{VZ}{\isacharparenright}{\kern0pt}\ \isabound{m}{\isachardot}{\kern0pt}\ \isaconst{omv}\ {\isacharparenleft}{\kern0pt}\isactrlbold {\isasymnot}\isaconst{bsub}\ {\isacharparenleft}{\kern0pt}\isactrlbold n\isabound{m}{\isacharparenright}{\kern0pt}\ \isavar{w}\ \isactrlbold {\isasymcdot}\ {\isacharparenleft}{\kern0pt}\isactrlbold n\isabound{v}{\isacharparenright}{\kern0pt}{\isacharparenright}{\kern0pt}\ {\isasymlbrace}\isaconst{True}{\isasymrbrace}}%
}%
\SNIP{Hybrids-Paper-Statements:thm:gtg-modelA-def-0}{%
\isakeywordONE{thm}\isamarkupfalse%
\ gtg{\isacharunderscore}{\kern0pt}modelA{\isacharunderscore}{\kern0pt}def%
\isanewline%
}%
\SNIP{Hybrids-Paper-Statements:thm:gtg-modelA-def-1}{%
\isa{\isaconst{gtg{\isacharunderscore}{\kern0pt}modelA}\ \isavar{mem}\ \isavar{memp}\ \isavar{mpair}\ \isavar{muni}\ \isavar{mpow}\ \isavar{mrep}\ \isavar{msep}\ \isavar{momg}\ \isavar{mch}\ \isavar{gzh}\ \isavar{gzv}\ {\isasymequiv}\ \isaconst{gz{\isacharunderscore}{\kern0pt}fpmodel}\ \isavar{mem}\ \isavar{memp}\ \isavar{mpair}\ \isavar{muni}\ \isavar{mpow}\ \isavar{mrep}\ \isavar{msep}\ \isavar{momg}\ \isavar{mch}\ \isavar{gzh}\ \isavar{gzv}\ {\isasymand}\ \isaconst{gtg{\isacharunderscore}{\kern0pt}modelA{\isacharunderscore}{\kern0pt}axioms}\ \isavar{mem}}%
}%
\SNIP{Hybrids-Paper-Statements:thm:gtg-modelA-axioms-def-0}{%
\isakeywordONE{thm}\isamarkupfalse%
\ gtg{\isacharunderscore}{\kern0pt}modelA{\isacharunderscore}{\kern0pt}axioms{\isacharunderscore}{\kern0pt}def%
\isanewline%
}%
\SNIP{Hybrids-Paper-Statements:thm:gtg-modelA-axioms-def-1}{%
\isa{\isaconst{gtg{\isacharunderscore}{\kern0pt}modelA{\isacharunderscore}{\kern0pt}axioms}\ \isavar{mem}\ {\isasymequiv}\ \isaconst{gtg{\isacharunderscore}{\kern0pt}axA}\ \isavar{mem}}%
}%
\SNIP{Hybrids-Paper-Statements:setup:8035c38477bdd65c+1-0-0}{%
hps{\isacharunderscore}{\kern0pt}prefer\ {\isacharbrackleft}{\kern0pt}{\isachardoublequote}{\kern0pt}grk{\isacharunderscore}{\kern0pt}ex{\isacharunderscore}{\kern0pt}A{\isadigit{0}}{\isachardoublequote}{\kern0pt}{\isacharcomma}{\kern0pt}\ {\isachardoublequote}{\kern0pt}grk{\isacharunderscore}{\kern0pt}ex{\isacharunderscore}{\kern0pt}id{\isachardoublequote}{\kern0pt}{\isacharcomma}{\kern0pt}\ {\isachardoublequote}{\kern0pt}gpg{\isacharunderscore}{\kern0pt}ctl{\isacharunderscore}{\kern0pt}PiNN{\isachardoublequote}{\kern0pt}{\isacharbrackright}{\kern0pt}%
}%
\SNIP{Hybrids-Paper-Statements:setup:8035c38477bdd65c+1-0}{%
\isakeywordONE{setup}\isamarkupfalse%
\ {\Cartouche{Hybrids-Paper-Statements:setup:8035c38477bdd65c+1}{0}{0}}%
\endisatagML
{\isafoldML}%
\isadelimML
\endisadelimML%
}%
\SNIP{Hybrids-Paper-Statements:context:rga+7-0}{%
\isakeywordONE{context}\isamarkupfalse%
\ rga%
}%
\SNIP{Hybrids-Paper-Statements:thm:sgm-pg-def+1-0}{%
\isakeywordONE{thm}\isamarkupfalse%
\ sgm{\isacharunderscore}{\kern0pt}pg{\isacharunderscore}{\kern0pt}def%
\isanewline%
}%
\SNIP{Hybrids-Paper-Statements:thm:sgm-pg-def+1-1}{%
\isa{\isaconst{sgm{\isacharunderscore}{\kern0pt}pg}\ \isavar{slt}\ \isavar{sR}\ \isavar{E}\ \isavar{ar}\ \isavar{lv}\ \isavar{ante}\ \isavar{X}\ {\isacharequal}{\kern0pt}\ {\isacharparenleft}{\kern0pt}\isaconst{sri{\isacharunderscore}{\kern0pt}host}\ \isavar{slt}\ \isavar{sR}\ \isavar{E}\ \isavar{ar}\ \isavar{lv}\ \isavar{ante}\ \isavar{X}\ {\isasymand}\ \isaconst{n{\isadigit{2}}pr}\ {\isacharparenleft}{\kern0pt}{\isasymlambda}\isabound{x}\ \isabound{y}{\isachardot}{\kern0pt}\ {\isasymlbrace}\isaconst{try{\isacharunderscore}{\kern0pt}rule}\ {\isacharparenleft}{\kern0pt}\isaconst{sri{\isacharunderscore}{\kern0pt}host{\isachardot}{\kern0pt}sri{\isacharunderscore}{\kern0pt}derives}\ \isavar{E}\ \isavar{ar}\ \isavar{ante}\ \isavar{X}\ {\isacharparenleft}{\kern0pt}{\isasymlambda}{\isacharunderscore}{\kern0pt}\ {\isacharunderscore}{\kern0pt}{\isachardot}{\kern0pt}\ {\isacharbrackleft}{\kern0pt}{\isacharbrackright}{\kern0pt}{\isacharparenright}{\kern0pt}{\isacharparenright}{\kern0pt}\ \isabound{x}\ \isabound{y}{\isasymrbrace}{\isacharparenright}{\kern0pt}\ {\isasymand}\ {\isacharparenleft}{\kern0pt}{\isasymforall}\isabound{c}{\isachardot}{\kern0pt}\ \isaconst{wftx}\ \isavar{E}\ \isabound{c}\ {\isasymlongrightarrow}\ \isaconst{prf{\isacharunderscore}{\kern0pt}derives{\isachardot}{\kern0pt}entails}\ {\isacharparenleft}{\kern0pt}\isaconst{sri{\isacharunderscore}{\kern0pt}host{\isachardot}{\kern0pt}sri{\isacharunderscore}{\kern0pt}derives}\ \isavar{E}\ \isavar{ar}\ \isavar{ante}\ \isavar{X}\ {\isacharparenleft}{\kern0pt}{\isasymlambda}{\isacharunderscore}{\kern0pt}\ {\isacharunderscore}{\kern0pt}{\isachardot}{\kern0pt}\ {\isacharbrackleft}{\kern0pt}{\isacharbrackright}{\kern0pt}{\isacharparenright}{\kern0pt}{\isacharparenright}{\kern0pt}\ {\isasymemptyset}\ \isabound{c}\ {\isacharequal}{\kern0pt}\ {\isacharparenleft}{\kern0pt}{\isasymexists}\isabound{s}{\isachardot}{\kern0pt}\ \isaconst{sri{\isacharunderscore}{\kern0pt}host{\isachardot}{\kern0pt}rko}\ \isavar{E}\ \isavar{ar}\ \isavar{lv}\ \isavar{ante}\ \isavar{X}\ {\isacharparenleft}{\kern0pt}{\isasymlambda}{\isacharunderscore}{\kern0pt}\ {\isacharunderscore}{\kern0pt}{\isachardot}{\kern0pt}\ {\isacharbrackleft}{\kern0pt}{\isacharbrackright}{\kern0pt}{\isacharparenright}{\kern0pt}\ {\isacharparenleft}{\kern0pt}\isaconst{sri{\isacharunderscore}{\kern0pt}host{\isachardot}{\kern0pt}sri{\isacharunderscore}{\kern0pt}L}\ \isavar{slt}\ \isavar{E}\ \isavar{ar}\ \isavar{lv}\ \isavar{ante}\ \isavar{X}\ {\isacharparenleft}{\kern0pt}{\isasymlambda}{\isacharunderscore}{\kern0pt}\ {\isacharunderscore}{\kern0pt}{\isachardot}{\kern0pt}\ {\isacharbrackleft}{\kern0pt}{\isacharbrackright}{\kern0pt}{\isacharparenright}{\kern0pt}{\isacharparenright}{\kern0pt}\ {\isacharparenleft}{\kern0pt}{\isasymlambda}{\isacharunderscore}{\kern0pt}{\isachardot}{\kern0pt}\ \isaconst{True}{\isacharparenright}{\kern0pt}\ \isabound{s}\ \isabound{c}\ {\isasymlbrace}\isaconst{True}{\isasymrbrace}{\isacharparenright}{\kern0pt}{\isacharparenright}{\kern0pt}{\isacharparenright}{\kern0pt}}%
}%
\SNIP{Hybrids-Paper-Statements:thm:sgm-pg-iff+1-0}{%
\isakeywordONE{thm}\isamarkupfalse%
\ sgm{\isacharunderscore}{\kern0pt}pg{\isacharunderscore}{\kern0pt}iff%
\isanewline%
}%
\SNIP{Hybrids-Paper-Statements:thm:sgm-pg-iff+1-1}{%
\isa{{\isasymlbrakk}\isaconst{sri{\isacharunderscore}{\kern0pt}host}\ \isavar{slt}\ \isavar{sR}\ \isavar{E}\ \isavar{ar}\ \isavar{lv}\ \isavar{ante}\ \isavar{X}{\isacharsemicolon}{\kern0pt}\ \isaconst{n{\isadigit{2}}pr}\ {\isacharparenleft}{\kern0pt}{\isasymlambda}\isabound{x}\ \isabound{y}{\isachardot}{\kern0pt}\ {\isasymlbrace}\isaconst{try{\isacharunderscore}{\kern0pt}rule}\ {\isacharparenleft}{\kern0pt}\isaconst{sri{\isacharunderscore}{\kern0pt}host{\isachardot}{\kern0pt}sri{\isacharunderscore}{\kern0pt}derives}\ \isavar{E}\ \isavar{ar}\ \isavar{ante}\ \isavar{X}\ {\isacharparenleft}{\kern0pt}{\isasymlambda}{\isacharunderscore}{\kern0pt}\ {\isacharunderscore}{\kern0pt}{\isachardot}{\kern0pt}\ {\isacharbrackleft}{\kern0pt}{\isacharbrackright}{\kern0pt}{\isacharparenright}{\kern0pt}{\isacharparenright}{\kern0pt}\ \isabound{x}\ \isabound{y}{\isasymrbrace}{\isacharparenright}{\kern0pt}{\isacharsemicolon}{\kern0pt}\ \isaconst{sri{\isacharunderscore}{\kern0pt}ordv}\ \isavar{slt}\ \isavar{sR}{\isasymrbrakk}\ {\isasymLongrightarrow}\ \isaconst{sgm{\isacharunderscore}{\kern0pt}pg}\ \isavar{slt}\ \isavar{sR}\ \isavar{E}\ \isavar{ar}\ \isavar{lv}\ \isavar{ante}\ \isavar{X}\ {\isacharequal}{\kern0pt}\ \isaconst{sri{\isacharunderscore}{\kern0pt}sound}\ \isavar{slt}\ \isavar{sR}\ \isavar{E}\ \isavar{ar}\ \isavar{lv}\ \isavar{ante}\ \isavar{X}}%
}%
\SNIP{Hybrids-Paper-Statements:thm:sgm-pg0-def+1-0}{%
\isakeywordONE{thm}\isamarkupfalse%
\ sgm{\isacharunderscore}{\kern0pt}pg{\isadigit{0}}{\isacharunderscore}{\kern0pt}def%
\isanewline%
}%
\SNIP{Hybrids-Paper-Statements:thm:sgm-pg0-def+1-1}{%
\isa{\isaconst{sgm{\isacharunderscore}{\kern0pt}pg{\isadigit{0}}}\ \isavar{S}\ {\isacharequal}{\kern0pt}\ {\isacharparenleft}{\kern0pt}\isaconst{gsem}\ \isavar{S}\ {\isasymand}\ \isaconst{n{\isadigit{2}}pr}\ {\isacharparenleft}{\kern0pt}{\isasymlambda}\isabound{x}\ \isabound{y}{\isachardot}{\kern0pt}\ {\isasymlbrace}\isaconst{try{\isacharunderscore}{\kern0pt}rule}\ \isavar{S}\ \isabound{x}\ \isabound{y}{\isasymrbrace}{\isacharparenright}{\kern0pt}\ {\isasymand}\ {\isacharparenleft}{\kern0pt}{\isasymforall}\isabound{c}{\isachardot}{\kern0pt}\ \isaconst{wft}\ \isabound{c}\ {\isasymlongrightarrow}\ \isaconst{prf{\isacharunderscore}{\kern0pt}derives{\isachardot}{\kern0pt}entails}\ \isavar{S}\ {\isasymemptyset}\ \isabound{c}\ {\isacharequal}{\kern0pt}\ {\isacharparenleft}{\kern0pt}{\isasymexists}\isabound{s}{\isachardot}{\kern0pt}\ \isaconst{gsem{\isachardot}{\kern0pt}gwosr}\ \isavar{S}\ \isabound{s}\ \isabound{c}\ {\isasymlbrace}\isaconst{True}{\isasymrbrace}{\isacharparenright}{\kern0pt}{\isacharparenright}{\kern0pt}{\isacharparenright}{\kern0pt}}%
}%
\SNIP{Hybrids-Paper-Statements:thm:sgm-rga-proof-grounded+1-0}{%
\isakeywordONE{thm}\isamarkupfalse%
\ sgm{\isacharunderscore}{\kern0pt}rga{\isacharunderscore}{\kern0pt}proof{\isacharunderscore}{\kern0pt}grounded%
\isanewline%
}%
\SNIP{Hybrids-Paper-Statements:thm:sgm-rga-proof-grounded+1-1}{%
\isa{\isaconst{sgm{\isacharunderscore}{\kern0pt}pg{\isadigit{0}}}\ \isaconst{derives}}%
}%
\SNIP{Hybrids-Paper-Statements:thm:sgm-iga-proof-grounded+1-0}{%
\isakeywordONE{thm}\isamarkupfalse%
\ sgm{\isacharunderscore}{\kern0pt}iga{\isacharunderscore}{\kern0pt}proof{\isacharunderscore}{\kern0pt}grounded%
\isanewline%
}%
\SNIP{Hybrids-Paper-Statements:thm:sgm-iga-proof-grounded+1-1}{%
\isa{\isaconst{sgm{\isacharunderscore}{\kern0pt}pg{\isadigit{0}}}\ \isaconst{gi{\isachardot}{\kern0pt}derives}}%
}%
\SNIP{Hybrids-Paper-Statements:thm:grk-pg+1-0}{%
\isakeywordONE{thm}\isamarkupfalse%
\ grk{\isacharunderscore}{\kern0pt}pg%
\isanewline%
}%
\SNIP{Hybrids-Paper-Statements:thm:grk-pg+1-1}{%
\isa{\isaconst{sgm{\isacharunderscore}{\kern0pt}pg}\ \isaconst{sri{\isacharunderscore}{\kern0pt}nlt}\ \isaconst{sri{\isacharunderscore}{\kern0pt}nR}\ \isaconst{grk{\isacharunderscore}{\kern0pt}E}\ \isaconst{grk{\isacharunderscore}{\kern0pt}ar}\ \isaconst{grk{\isacharunderscore}{\kern0pt}lv}\ \isaconst{grk{\isacharunderscore}{\kern0pt}ante}\ \isaconst{sri{\isacharunderscore}{\kern0pt}noX}}%
}%
\SNIP{Hybrids-Paper-Statements:thm:rga-open-iff+1-0}{%
\isakeywordONE{thm}\isamarkupfalse%
\ rga{\isacharunderscore}{\kern0pt}open{\isacharunderscore}{\kern0pt}iff%
\isanewline%
}%
\SNIP{Hybrids-Paper-Statements:thm:rga-open-iff+1-1}{%
\isa{\isaconst{wft}\ \isavar{c}\ {\isasymLongrightarrow}\ {\isacharparenleft}{\kern0pt}{\isasymemptyset}\ {\isasymturnstile}\ \isavar{c}{\isacharparenright}{\kern0pt}\ {\isacharequal}{\kern0pt}\ {\isacharparenleft}{\kern0pt}{\isasymexists}\isabound{s}{\isachardot}{\kern0pt}\ \isaconst{osr}\ \isabound{s}\ \isavar{c}\ {\isasymlbrace}\isaconst{True}{\isasymrbrace}{\isacharparenright}{\kern0pt}}%
}%
\SNIP{Hybrids-Paper-Statements:thm:gi-gwosr-open-iff+1-0}{%
\isakeywordONE{thm}\isamarkupfalse%
\ gi{\isacharunderscore}{\kern0pt}gwosr{\isacharunderscore}{\kern0pt}open{\isacharunderscore}{\kern0pt}iff%
\isanewline%
}%
\SNIP{Hybrids-Paper-Statements:thm:gi-gwosr-open-iff+1-1}{%
\isa{\isaconst{wft}\ \isavar{c}\ {\isasymLongrightarrow}\ \isaconst{prf{\isacharunderscore}{\kern0pt}derives{\isachardot}{\kern0pt}entails}\ \isaconst{gi{\isachardot}{\kern0pt}derives}\ {\isasymemptyset}\ \isavar{c}\ {\isacharequal}{\kern0pt}\ {\isacharparenleft}{\kern0pt}{\isasymexists}\isabound{s}{\isachardot}{\kern0pt}\ \isaconst{gsem{\isachardot}{\kern0pt}gwosr}\ \isaconst{gi{\isachardot}{\kern0pt}derives}\ \isabound{s}\ \isavar{c}\ {\isasymlbrace}\isaconst{True}{\isasymrbrace}{\isacharparenright}{\kern0pt}}%
}%
\SNIP{Hybrids-Paper-Statements:thm:ex-oga-not-gsem-sound+1-0}{%
\isakeywordONE{thm}\isamarkupfalse%
\ ex{\isacharunderscore}{\kern0pt}oga{\isacharunderscore}{\kern0pt}not{\isacharunderscore}{\kern0pt}gsem{\isacharunderscore}{\kern0pt}sound%
\isanewline%
}%
\SNIP{Hybrids-Paper-Statements:thm:ex-oga-not-gsem-sound+1-1}{%
\isa{{\isasymnot}\ \isaconst{gsem{\isacharunderscore}{\kern0pt}sound}\ \isaconst{oga{\isachardot}{\kern0pt}derives}\ \isavar{X}}%
}%
\SNIP{Hybrids-Paper-Statements:context:sri-tab-rev+3-0}{%
\isakeywordONE{context}\isamarkupfalse%
\ sri{\isacharunderscore}{\kern0pt}tab{\isacharunderscore}{\kern0pt}rev%
}%
\SNIP{Hybrids-Paper-Statements:thm:sgm-noX-pg+1-0}{%
\isakeywordONE{thm}\isamarkupfalse%
\ sgm{\isacharunderscore}{\kern0pt}noX{\isacharunderscore}{\kern0pt}pg%
\isanewline%
}%
\SNIP{Hybrids-Paper-Statements:thm:sgm-noX-pg+1-1}{%
\isa{\isaconst{sri{\isacharunderscore}{\kern0pt}tab{\isacharunderscore}{\kern0pt}rev}\ \isavar{slt}\ \isavar{sR}\ \isavar{E}\ \isavar{ar}\ \isavar{lv}\ \isavar{ante}\ \isavar{arC}\ \isavar{anteC}\ {\isasymLongrightarrow}\ \isaconst{sgm{\isacharunderscore}{\kern0pt}pg}\ \isavar{slt}\ \isavar{sR}\ \isavar{E}\ \isavar{ar}\ \isavar{lv}\ \isavar{ante}\ \isaconst{sri{\isacharunderscore}{\kern0pt}noX}}%
}%
\SNIP{Hybrids-Paper-Statements:thm:sgm-noX-true-iff+1-0}{%
\isakeywordONE{thm}\isamarkupfalse%
\ sgm{\isacharunderscore}{\kern0pt}noX{\isacharunderscore}{\kern0pt}true{\isacharunderscore}{\kern0pt}iff%
\isanewline%
}%
\SNIP{Hybrids-Paper-Statements:thm:sgm-noX-true-iff+1-1}{%
\isa{{\isasymlbrakk}\isaconst{sri{\isacharunderscore}{\kern0pt}tab{\isacharunderscore}{\kern0pt}rev}\ \isavar{slt}\ \isavar{sR}\ \isavar{E}\ \isavar{ar}\ \isavar{lv}\ \isavar{ante}\ \isavar{arC}\ \isavar{anteC}{\isacharsemicolon}{\kern0pt}\ \isaconst{wftx}\ \isavar{E}\ \isavar{c}{\isasymrbrakk}\ {\isasymLongrightarrow}\ \isaconst{prf{\isacharunderscore}{\kern0pt}derives{\isachardot}{\kern0pt}entails}\ {\isacharparenleft}{\kern0pt}\isaconst{sri{\isacharunderscore}{\kern0pt}host{\isachardot}{\kern0pt}sri{\isacharunderscore}{\kern0pt}derives}\ \isavar{E}\ \isavar{ar}\ \isavar{ante}\ \isaconst{sri{\isacharunderscore}{\kern0pt}noX}\ {\isacharparenleft}{\kern0pt}{\isasymlambda}{\isacharunderscore}{\kern0pt}\ {\isacharunderscore}{\kern0pt}{\isachardot}{\kern0pt}\ {\isacharbrackleft}{\kern0pt}{\isacharbrackright}{\kern0pt}{\isacharparenright}{\kern0pt}{\isacharparenright}{\kern0pt}\ {\isasymemptyset}\ \isavar{c}\ {\isacharequal}{\kern0pt}\ {\isacharparenleft}{\kern0pt}{\isasymexists}\isabound{s}{\isachardot}{\kern0pt}\ \isaconst{sri{\isacharunderscore}{\kern0pt}host{\isachardot}{\kern0pt}rko}\ \isavar{E}\ \isavar{ar}\ \isavar{lv}\ \isavar{ante}\ \isaconst{sri{\isacharunderscore}{\kern0pt}noX}\ {\isacharparenleft}{\kern0pt}{\isasymlambda}{\isacharunderscore}{\kern0pt}\ {\isacharunderscore}{\kern0pt}{\isachardot}{\kern0pt}\ {\isacharbrackleft}{\kern0pt}{\isacharbrackright}{\kern0pt}{\isacharparenright}{\kern0pt}\ {\isacharparenleft}{\kern0pt}\isaconst{sri{\isacharunderscore}{\kern0pt}host{\isachardot}{\kern0pt}sri{\isacharunderscore}{\kern0pt}L}\ \isavar{slt}\ \isavar{E}\ \isavar{ar}\ \isavar{lv}\ \isavar{ante}\ \isaconst{sri{\isacharunderscore}{\kern0pt}noX}\ {\isacharparenleft}{\kern0pt}{\isasymlambda}{\isacharunderscore}{\kern0pt}\ {\isacharunderscore}{\kern0pt}{\isachardot}{\kern0pt}\ {\isacharbrackleft}{\kern0pt}{\isacharbrackright}{\kern0pt}{\isacharparenright}{\kern0pt}{\isacharparenright}{\kern0pt}\ {\isacharparenleft}{\kern0pt}{\isasymlambda}{\isacharunderscore}{\kern0pt}{\isachardot}{\kern0pt}\ \isaconst{True}{\isacharparenright}{\kern0pt}\ \isabound{s}\ \isavar{c}\ {\isasymlbrace}\isaconst{True}{\isasymrbrace}{\isacharparenright}{\kern0pt}}%
}%
\SNIP{Hybrids-Paper-Statements:thm:sgm-noX-re+1-0}{%
\isakeywordONE{thm}\isamarkupfalse%
\ sgm{\isacharunderscore}{\kern0pt}noX{\isacharunderscore}{\kern0pt}re%
\isanewline%
}%
\SNIP{Hybrids-Paper-Statements:thm:sgm-noX-re+1-1}{%
\isa{\isaconst{sri{\isacharunderscore}{\kern0pt}tab{\isacharunderscore}{\kern0pt}rev}\ \isavar{slt}\ \isavar{sR}\ \isavar{E}\ \isavar{ar}\ \isavar{lv}\ \isavar{ante}\ \isavar{arC}\ \isavar{anteC}\ {\isasymLongrightarrow}\ \isaconst{renp}\ {\isacharparenleft}{\kern0pt}{\isasymlambda}\isabound{z}{\isachardot}{\kern0pt}\ \isaconst{prf{\isacharunderscore}{\kern0pt}derives{\isachardot}{\kern0pt}entails}\ {\isacharparenleft}{\kern0pt}\isaconst{sri{\isacharunderscore}{\kern0pt}host{\isachardot}{\kern0pt}sri{\isacharunderscore}{\kern0pt}derives}\ \isavar{E}\ \isavar{ar}\ \isavar{ante}\ \isaconst{sri{\isacharunderscore}{\kern0pt}noX}\ {\isacharparenleft}{\kern0pt}{\isasymlambda}{\isacharunderscore}{\kern0pt}\ {\isacharunderscore}{\kern0pt}{\isachardot}{\kern0pt}\ {\isacharbrackleft}{\kern0pt}{\isacharbrackright}{\kern0pt}{\isacharparenright}{\kern0pt}{\isacharparenright}{\kern0pt}\ {\isacharparenleft}{\kern0pt}\isaconst{decode}\ {\isacharparenleft}{\kern0pt}\isaconst{cpx}\ \isabound{z}{\isacharparenright}{\kern0pt}{\isacharparenright}{\kern0pt}\ {\isacharparenleft}{\kern0pt}\isaconst{decode}\ {\isacharparenleft}{\kern0pt}\isaconst{cpy}\ \isabound{z}{\isacharparenright}{\kern0pt}{\isacharparenright}{\kern0pt}{\isacharparenright}{\kern0pt}}%
}%
\SNIP{Hybrids-Paper-Statements:context:sri-sound+3-0}{%
\isakeywordONE{context}\isamarkupfalse%
\ sri{\isacharunderscore}{\kern0pt}sound%
}%
\SNIP{Hybrids-Paper-Statements:thm:sri-true-iff-full+1-0}{%
\isakeywordONE{thm}\isamarkupfalse%
\ sri{\isacharunderscore}{\kern0pt}true{\isacharunderscore}{\kern0pt}iff{\isacharunderscore}{\kern0pt}full%
\isanewline%
}%
\SNIP{Hybrids-Paper-Statements:thm:sri-true-iff-full+1-1}{%
\isa{{\isasymlbrakk}\isaconst{sri{\isacharunderscore}{\kern0pt}sound}\ \isavar{slt}\ \isavar{sR}\ \isavar{E}\ \isavar{ar}\ \isavar{lv}\ \isavar{ante}\ \isavar{X}{\isacharsemicolon}{\kern0pt}\ \isaconst{wftx}\ \isavar{E}\ \isavar{c}{\isasymrbrakk}\ {\isasymLongrightarrow}\ \isaconst{prf{\isacharunderscore}{\kern0pt}derives{\isachardot}{\kern0pt}entails}\ {\isacharparenleft}{\kern0pt}\isaconst{sri{\isacharunderscore}{\kern0pt}host{\isachardot}{\kern0pt}sri{\isacharunderscore}{\kern0pt}derives}\ \isavar{E}\ \isavar{ar}\ \isavar{ante}\ \isavar{X}\ {\isacharparenleft}{\kern0pt}{\isasymlambda}{\isacharunderscore}{\kern0pt}\ {\isacharunderscore}{\kern0pt}{\isachardot}{\kern0pt}\ {\isacharbrackleft}{\kern0pt}{\isacharbrackright}{\kern0pt}{\isacharparenright}{\kern0pt}{\isacharparenright}{\kern0pt}\ {\isasymemptyset}\ \isavar{c}\ {\isacharequal}{\kern0pt}\ {\isacharparenleft}{\kern0pt}{\isasymexists}\isabound{s}{\isachardot}{\kern0pt}\ \isaconst{sri{\isacharunderscore}{\kern0pt}tab{\isachardot}{\kern0pt}rkof}\ \isavar{E}\ \isavar{ar}\ \isavar{ante}\ {\isacharparenleft}{\kern0pt}\isaconst{prf{\isacharunderscore}{\kern0pt}derives{\isachardot}{\kern0pt}proves}\ {\isacharparenleft}{\kern0pt}\isaconst{sri{\isacharunderscore}{\kern0pt}host{\isachardot}{\kern0pt}sri{\isacharunderscore}{\kern0pt}derives}\ \isavar{E}\ \isavar{ar}\ \isavar{ante}\ \isavar{X}\ {\isacharparenleft}{\kern0pt}{\isasymlambda}{\isacharunderscore}{\kern0pt}\ {\isacharunderscore}{\kern0pt}{\isachardot}{\kern0pt}\ {\isacharbrackleft}{\kern0pt}{\isacharbrackright}{\kern0pt}{\isacharparenright}{\kern0pt}{\isacharparenright}{\kern0pt}{\isacharparenright}{\kern0pt}\ \isabound{s}\ \isavar{c}\ {\isasymlbrace}\isaconst{True}{\isasymrbrace}{\isacharparenright}{\kern0pt}}%
}%
\SNIP{Hybrids-Paper-Statements:thm:sri-cert-full+1-0}{%
\isakeywordONE{thm}\isamarkupfalse%
\ sri{\isacharunderscore}{\kern0pt}cert{\isacharunderscore}{\kern0pt}full%
\isanewline%
}%
\SNIP{Hybrids-Paper-Statements:thm:sri-cert-full+1-1}{%
\isa{\isaconst{sri{\isacharunderscore}{\kern0pt}sound}\ \isavar{slt}\ \isavar{sR}\ \isavar{E}\ \isavar{ar}\ \isavar{lv}\ \isavar{ante}\ \isavar{X}\ {\isasymLongrightarrow}\ \isaconst{sri{\isacharunderscore}{\kern0pt}host{\isachardot}{\kern0pt}rko}\ \isavar{E}\ \isavar{ar}\ \isavar{lv}\ \isavar{ante}\ \isavar{X}\ {\isacharparenleft}{\kern0pt}{\isasymlambda}{\isacharunderscore}{\kern0pt}\ {\isacharunderscore}{\kern0pt}{\isachardot}{\kern0pt}\ {\isacharbrackleft}{\kern0pt}{\isacharbrackright}{\kern0pt}{\isacharparenright}{\kern0pt}\ {\isacharparenleft}{\kern0pt}\isaconst{sri{\isacharunderscore}{\kern0pt}host{\isachardot}{\kern0pt}sri{\isacharunderscore}{\kern0pt}L}\ \isavar{slt}\ \isavar{E}\ \isavar{ar}\ \isavar{lv}\ \isavar{ante}\ \isavar{X}\ {\isacharparenleft}{\kern0pt}{\isasymlambda}{\isacharunderscore}{\kern0pt}\ {\isacharunderscore}{\kern0pt}{\isachardot}{\kern0pt}\ {\isacharbrackleft}{\kern0pt}{\isacharbrackright}{\kern0pt}{\isacharparenright}{\kern0pt}{\isacharparenright}{\kern0pt}\ {\isacharparenleft}{\kern0pt}{\isasymlambda}{\isacharunderscore}{\kern0pt}{\isachardot}{\kern0pt}\ \isaconst{True}{\isacharparenright}{\kern0pt}\ \isavar{s}\ \isavar{t}\ \isavar{r}\ {\isacharequal}{\kern0pt}\ \isaconst{sri{\isacharunderscore}{\kern0pt}tab{\isachardot}{\kern0pt}rkof}\ \isavar{E}\ \isavar{ar}\ \isavar{ante}\ {\isacharparenleft}{\kern0pt}\isaconst{prf{\isacharunderscore}{\kern0pt}derives{\isachardot}{\kern0pt}proves}\ {\isacharparenleft}{\kern0pt}\isaconst{sri{\isacharunderscore}{\kern0pt}host{\isachardot}{\kern0pt}sri{\isacharunderscore}{\kern0pt}derives}\ \isavar{E}\ \isavar{ar}\ \isavar{ante}\ \isavar{X}\ {\isacharparenleft}{\kern0pt}{\isasymlambda}{\isacharunderscore}{\kern0pt}\ {\isacharunderscore}{\kern0pt}{\isachardot}{\kern0pt}\ {\isacharbrackleft}{\kern0pt}{\isacharbrackright}{\kern0pt}{\isacharparenright}{\kern0pt}{\isacharparenright}{\kern0pt}{\isacharparenright}{\kern0pt}\ \isavar{s}\ \isavar{t}\ \isavar{r}}%
}%
\SNIP{Hybrids-Paper-Statements:thm:sri-base-omega-true+1-0}{%
\isakeywordONE{thm}\isamarkupfalse%
\ sri{\isacharunderscore}{\kern0pt}base{\isacharunderscore}{\kern0pt}omega{\isacharunderscore}{\kern0pt}true%
\isanewline%
}%
\SNIP{Hybrids-Paper-Statements:thm:sri-base-omega-true+1-1}{%
\isa{{\isasymlbrakk}\isaconst{sri{\isacharunderscore}{\kern0pt}sound}\ \isavar{slt}\ \isavar{sR}\ \isavar{E}\ \isavar{ar}\ \isavar{lv}\ \isavar{ante}\ \isavar{X}{\isacharsemicolon}{\kern0pt}\ \isaconst{prf{\isacharunderscore}{\kern0pt}derives{\isachardot}{\kern0pt}entails}\ {\isacharparenleft}{\kern0pt}\isaconst{sri{\isacharunderscore}{\kern0pt}host{\isachardot}{\kern0pt}sri{\isacharunderscore}{\kern0pt}derives}\ \isavar{E}\ \isavar{ar}\ \isavar{ante}\ \isavar{X}\ {\isacharparenleft}{\kern0pt}{\isasymlambda}{\isacharunderscore}{\kern0pt}\ {\isacharunderscore}{\kern0pt}{\isachardot}{\kern0pt}\ {\isacharbrackleft}{\kern0pt}{\isacharbrackright}{\kern0pt}{\isacharparenright}{\kern0pt}{\isacharparenright}{\kern0pt}\ {\isasymemptyset}\ \isavar{c}{\isacharsemicolon}{\kern0pt}\ \isaconst{wft}\ \isavar{c}{\isasymrbrakk}\ {\isasymLongrightarrow}\ \isaconst{omv}\ \isavar{c}\ {\isasymlbrace}\isaconst{True}{\isasymrbrace}}%
}%
\SNIP{Hybrids-Paper-Statements:context:sri-host0+3-0}{%
\isakeywordONE{context}\isamarkupfalse%
\ sri{\isacharunderscore}{\kern0pt}host{\isadigit{0}}%
}%
\SNIP{Hybrids-Paper-Statements:thm:sri-not-gsem-sound+1-0}{%
\isakeywordONE{thm}\isamarkupfalse%
\ sri{\isacharunderscore}{\kern0pt}not{\isacharunderscore}{\kern0pt}gsem{\isacharunderscore}{\kern0pt}sound%
\isanewline%
}%
\SNIP{Hybrids-Paper-Statements:thm:sri-not-gsem-sound+1-1}{%
\isa{{\isasymlbrakk}\isaconst{sri{\isacharunderscore}{\kern0pt}host{\isadigit{0}}}\ \isavar{slt}\ \isavar{sR}\ \isavar{E}\ \isavar{ar}\ \isavar{lv}\ \isavar{ante}\ \isavar{X}{\isacharsemicolon}{\kern0pt}\ \isavar{k}\ {\isasymin}\ \isavar{E}{\isasymrbrakk}\ {\isasymLongrightarrow}\ {\isasymnexists}\isabound{S}\ \isabound{X{\isacharprime}{\kern0pt}}{\isachardot}{\kern0pt}\ \isaconst{gsem{\isacharunderscore}{\kern0pt}sound}\ \isabound{S}\ \isabound{X{\isacharprime}{\kern0pt}}\ {\isasymand}\ {\isacharparenleft}{\kern0pt}{\isasymforall}\isabound{P}\ \isabound{{\isasymGamma}}\ \isabound{c}{\isachardot}{\kern0pt}\ \isaconst{sri{\isacharunderscore}{\kern0pt}host{\isachardot}{\kern0pt}sri{\isacharunderscore}{\kern0pt}derives}\ \isavar{E}\ \isavar{ar}\ \isavar{ante}\ \isavar{X}\ {\isacharparenleft}{\kern0pt}{\isasymlambda}{\isacharunderscore}{\kern0pt}\ {\isacharunderscore}{\kern0pt}{\isachardot}{\kern0pt}\ {\isacharbrackleft}{\kern0pt}{\isacharbrackright}{\kern0pt}{\isacharparenright}{\kern0pt}\ \isabound{P}\ \isabound{{\isasymGamma}}\ \isabound{c}\ {\isasymlongrightarrow}\ \isabound{S}\ \isabound{P}\ \isabound{{\isasymGamma}}\ \isabound{c}{\isacharparenright}{\kern0pt}}%
}%
\SNIP{Hybrids-Paper-Statements:setup:8aee8f4e5871446c+2-0-0}{%
hps{\isacharunderscore}{\kern0pt}prefer\ {\isacharbrackleft}{\kern0pt}{\isachardoublequote}{\kern0pt}gma{\isacharunderscore}{\kern0pt}ex{\isacharunderscore}{\kern0pt}A{\isadigit{0}}{\isachardoublequote}{\kern0pt}{\isacharcomma}{\kern0pt}\ {\isachardoublequote}{\kern0pt}gpg{\isacharunderscore}{\kern0pt}ctl{\isacharunderscore}{\kern0pt}idf{\isachardoublequote}{\kern0pt}{\isacharcomma}{\kern0pt}\ {\isachardoublequote}{\kern0pt}gpg{\isacharunderscore}{\kern0pt}ctl{\isacharunderscore}{\kern0pt}PiNN{\isachardoublequote}{\kern0pt}{\isacharbrackright}{\kern0pt}%
}%
\SNIP{Hybrids-Paper-Statements:setup:8aee8f4e5871446c+2-0}{%
\isakeywordONE{setup}\isamarkupfalse%
\ {\Cartouche{Hybrids-Paper-Statements:setup:8aee8f4e5871446c+2}{0}{0}}%
\endisatagML
{\isafoldML}%
\isadelimML%
}%
\SNIP{Hybrids-Paper-Statements:context:rga-syntax+5-0}{%
\isakeywordONE{context}\isamarkupfalse%
\ rga{\isacharunderscore}{\kern0pt}syntax%
}%
\SNIP{Hybrids-Paper-Statements:thm:hyb1-rga+1-0}{%
\isakeywordONE{thm}\isamarkupfalse%
\ hyb{\isadigit{1}}{\isacharunderscore}{\kern0pt}rga%
\isanewline%
}%
\SNIP{Hybrids-Paper-Statements:thm:hyb1-rga+1-1}{%
\isa{\isaconst{prf{\isacharunderscore}{\kern0pt}derives{\isachardot}{\kern0pt}entails}\ \isaconst{rga{\isachardot}{\kern0pt}derives}\ \isavar{H}\ \isavar{c}\ {\isasymLongrightarrow}\ \isaconst{gtg{\isacharunderscore}{\kern0pt}ent}\ \isaconst{UNIV}\ \isaconst{TwA}\ \isavar{H}\ \isavar{c}}%
}%
\SNIP{Hybrids-Paper-Statements:thm:hyb1-zfc+1-0}{%
\isakeywordONE{thm}\isamarkupfalse%
\ hyb{\isadigit{1}}{\isacharunderscore}{\kern0pt}zfc%
\isanewline%
}%
\SNIP{Hybrids-Paper-Statements:thm:hyb1-zfc+1-1}{%
\isa{{\isasymlbrakk}\isaconst{prf{\isacharunderscore}{\kern0pt}derives{\isachardot}{\kern0pt}valid}\ {\isacharparenleft}{\kern0pt}\isaconst{zf{\isacharunderscore}{\kern0pt}syntax{\isachardot}{\kern0pt}derives}\ {\isasymlbrace}\isaconst{roNot}{\isasymrbrace}\ {\isasymlbrace}\isaconst{roOr}{\isasymrbrace}\ {\isasymlbrace}\isaconst{roEq}{\isasymrbrace}\ {\isadigit{1}}{\isadigit{0}}\ {\isadigit{1}}{\isadigit{1}}\ \isavar{wac}{\isacharparenright}{\kern0pt}\ \isavar{P}{\isacharsemicolon}{\kern0pt}\ \isaconst{zf{\isacharunderscore}{\kern0pt}syntax{\isachardot}{\kern0pt}zz{\isacharunderscore}{\kern0pt}zwf{\isacharunderscore}{\kern0pt}prf}\ {\isasymlbrace}\isaconst{roNot}{\isasymrbrace}\ {\isasymlbrace}\isaconst{roOr}{\isasymrbrace}\ {\isasymlbrace}\isaconst{roEq}{\isasymrbrace}\ {\isadigit{1}}{\isadigit{0}}\ {\isadigit{1}}{\isadigit{1}}\ \isavar{P}{\isacharsemicolon}{\kern0pt}\ \isavar{P}\ {\isasymC}{\isasymlbrakk}{\isacharbraceleft}{\kern0pt}{\isacharbar}{\kern0pt}{\isacharbar}{\kern0pt}{\isacharbraceright}{\kern0pt}\ {\isasymturnstile}\ \isavar{c}{\isasymrbrakk}{\isacharsemicolon}{\kern0pt}\ {\isasymAnd}\isabound{i}{\isachardot}{\kern0pt}\ {\isasymnot}\ \isaconst{free}\ \isabound{i}\ \isavar{c}{\isasymrbrakk}\ {\isasymLongrightarrow}\ \isaconst{gtg{\isacharunderscore}{\kern0pt}ent}\ \isaconst{UNIV}\ \isaconst{TwA}\ {\isacharbraceleft}{\kern0pt}{\isacharbar}{\kern0pt}{\isacharbar}{\kern0pt}{\isacharbraceright}{\kern0pt}\ {\isacharparenleft}{\kern0pt}\isaconst{gset{\isacharunderscore}{\kern0pt}ops{\isachardot}{\kern0pt}gz{\isacharunderscore}{\kern0pt}tr}\ \isaconst{gzEq}\ \isaconst{gzMem}\ \isaconst{gzAll}\ \isavar{c}{\isacharparenright}{\kern0pt}}%
}%
\SNIP{Hybrids-Paper-Statements:thm:hyb1-ConS+1-0}{%
\isakeywordONE{thm}\isamarkupfalse%
\ hyb{\isadigit{1}}{\isacharunderscore}{\kern0pt}ConS%
\isanewline%
}%
\SNIP{Hybrids-Paper-Statements:thm:hyb1-ConS+1-1}{%
\isa{\isaconst{gtg{\isacharunderscore}{\kern0pt}ent}\ \isaconst{UNIV}\ \isaconst{TwA}\ {\isasymemptyset}\ {\isacharparenleft}{\kern0pt}\isaconst{rga{\isachardot}{\kern0pt}ConOf}\ {\isacharparenleft}{\kern0pt}\isaconst{rga{\isachardot}{\kern0pt}iChkD}\ {\isacharparenleft}{\kern0pt}\isaconst{rga{\isachardot}{\kern0pt}drvChkIdxG}\ \isaconst{rga{\isachardot}{\kern0pt}cz{\isacharunderscore}{\kern0pt}tblZFCS}{\isacharparenright}{\kern0pt}{\isacharparenright}{\kern0pt}\ \isaconst{rga{\isachardot}{\kern0pt}cz{\isacharunderscore}{\kern0pt}badE}{\isacharparenright}{\kern0pt}}%
}%
\SNIP{Hybrids-Paper-Statements:thm:hyb1-ConUA+1-0}{%
\isakeywordONE{thm}\isamarkupfalse%
\ hyb{\isadigit{1}}{\isacharunderscore}{\kern0pt}ConUA%
\isanewline%
}%
\SNIP{Hybrids-Paper-Statements:thm:hyb1-ConUA+1-1}{%
\isa{\isaconst{gtg{\isacharunderscore}{\kern0pt}ent}\ \isaconst{UNIV}\ \isaconst{TwA}\ {\isasymemptyset}\ {\isacharparenleft}{\kern0pt}\isaconst{rga{\isachardot}{\kern0pt}ConOf}\ {\isacharparenleft}{\kern0pt}\isaconst{rga{\isachardot}{\kern0pt}iChkD}\ {\isacharparenleft}{\kern0pt}\isaconst{rga{\isachardot}{\kern0pt}drvChkIdxG}\ {\isacharparenleft}{\kern0pt}\isaconst{rga{\isachardot}{\kern0pt}gtgc{\isacharunderscore}{\kern0pt}tbl}\ {\isacharbrackleft}{\kern0pt}\isaconst{gtg{\isacharunderscore}{\kern0pt}cAxA}{\isacharbrackright}{\kern0pt}{\isacharparenright}{\kern0pt}{\isacharparenright}{\kern0pt}{\isacharparenright}{\kern0pt}\ \isaconst{rga{\isachardot}{\kern0pt}cz{\isacharunderscore}{\kern0pt}badE}{\isacharparenright}{\kern0pt}}%
}%
\SNIP{Hybrids-Paper-Statements:thm:hyb1-types+1-0}{%
\isakeywordONE{thm}\isamarkupfalse%
\ hyb{\isadigit{1}}{\isacharunderscore}{\kern0pt}types%
\isanewline%
}%
\SNIP{Hybrids-Paper-Statements:thm:hyb1-types+1-1}{%
\isa{\isaconst{gml{\isacharunderscore}{\kern0pt}nat}\ \isaconst{gzS}\ \isaconst{gzEq}\ \isaconst{gzMem}\ \isaconst{gzAll}\ {\isacharparenleft}{\kern0pt}\isaconst{wftx}\ \isaconst{gzE}{\isacharparenright}{\kern0pt}\ {\isacharparenleft}{\kern0pt}\isaconst{hstepx}\ \isaconst{gzE}{\isacharparenright}{\kern0pt}\ {\isacharparenleft}{\kern0pt}\isaconst{gtg{\isacharunderscore}{\kern0pt}ent}\ \isaconst{UNIV}\ \isaconst{TwA}{\isacharparenright}{\kern0pt}\ \isaconst{gzEmp}\ \isaconst{gzPair}\ \isaconst{gzUni}\ \isaconst{gzPow}\ \isaconst{gzSep}\ \isaconst{gzRep}\ \isaconst{gzOmg}\isasep\isanewline%
}%
\SNIP{Hybrids-Paper-Statements:thm:hyb1-types+1-2}{%
\isaconst{gml{\isacharunderscore}{\kern0pt}der}\ {\isacharparenleft}{\kern0pt}\isaconst{JEl}\ {\isacharbrackleft}{\kern0pt}{\isacharbrackright}{\kern0pt}\ \isavar{c}\ {\isacharparenleft}{\kern0pt}\isaconst{gmlFin}\ {\isadigit{0}}{\isacharparenright}{\kern0pt}{\isacharparenright}{\kern0pt}\ {\isasymLongrightarrow}\ \isaconst{gtg{\isacharunderscore}{\kern0pt}ent}\ \isaconst{UNIV}\ \isaconst{TwA}\ {\isacharbraceleft}{\kern0pt}{\isacharbar}{\kern0pt}{\isacharbar}{\kern0pt}{\isacharbraceright}{\kern0pt}\ {\isacharparenleft}{\kern0pt}\isactrlbold {\isadigit{0}}\ \isactrlbold {\isacharequal}{\kern0pt}\ \isactrlbold {\isadigit{1}}{\isacharparenright}{\kern0pt}\isasep\isanewline%
}%
\SNIP{Hybrids-Paper-Statements:thm:hyb1-types+1-3}{%
\isaconst{gml{\isacharunderscore}{\kern0pt}der}\ {\isacharparenleft}{\kern0pt}\isaconst{JElEq}\ {\isacharbrackleft}{\kern0pt}{\isacharbrackright}{\kern0pt}\ \isaconst{gmlZero}\ {\isacharparenleft}{\kern0pt}\isaconst{gmlSuc}\ \isaconst{gmlZero}{\isacharparenright}{\kern0pt}\ \isaconst{gmlNat}{\isacharparenright}{\kern0pt}\ {\isasymLongrightarrow}\ \isaconst{gtg{\isacharunderscore}{\kern0pt}ent}\ \isaconst{UNIV}\ \isaconst{TwA}\ {\isacharbraceleft}{\kern0pt}{\isacharbar}{\kern0pt}{\isacharbar}{\kern0pt}{\isacharbraceright}{\kern0pt}\ {\isacharparenleft}{\kern0pt}\isactrlbold {\isadigit{0}}\ \isactrlbold {\isacharequal}{\kern0pt}\ \isactrlbold {\isadigit{1}}{\isacharparenright}{\kern0pt}\isasep\isanewline%
}%
\SNIP{Hybrids-Paper-Statements:thm:hyb1-types+1-4}{%
\isaconst{gmt{\isacharunderscore}{\kern0pt}der}\ {\isasyminfinity}\ {\isacharparenleft}{\kern0pt}\isaconst{gmtJEl}\ {\isacharbrackleft}{\kern0pt}{\isacharbrackright}{\kern0pt}\ \isavar{e}\ {\isacharparenleft}{\kern0pt}\isaconst{gmtFin}\ {\isadigit{0}}{\isacharparenright}{\kern0pt}{\isacharparenright}{\kern0pt}\ {\isasymLongrightarrow}\ \isaconst{gtg{\isacharunderscore}{\kern0pt}ent}\ \isaconst{UNIV}\ \isaconst{TwA}\ {\isacharbraceleft}{\kern0pt}{\isacharbar}{\kern0pt}{\isacharbar}{\kern0pt}{\isacharbraceright}{\kern0pt}\ {\isacharparenleft}{\kern0pt}\isactrlbold {\isadigit{0}}\ \isactrlbold {\isacharequal}{\kern0pt}\ \isactrlbold {\isadigit{1}}{\isacharparenright}{\kern0pt}\isasep\isanewline%
}%
\SNIP{Hybrids-Paper-Statements:thm:hyb1-types+1-5}{%
\isaconst{gmt{\isacharunderscore}{\kern0pt}der}\ {\isasyminfinity}\ {\isacharparenleft}{\kern0pt}\isaconst{gmtJElEq}\ {\isacharbrackleft}{\kern0pt}{\isacharbrackright}{\kern0pt}\ \isaconst{gmtZero}\ {\isacharparenleft}{\kern0pt}\isaconst{gmtSuc}\ \isaconst{gmtZero}{\isacharparenright}{\kern0pt}\ \isaconst{gmtNat}{\isacharparenright}{\kern0pt}\ {\isasymLongrightarrow}\ \isaconst{gtg{\isacharunderscore}{\kern0pt}ent}\ \isaconst{UNIV}\ \isaconst{TwA}\ {\isacharbraceleft}{\kern0pt}{\isacharbar}{\kern0pt}{\isacharbar}{\kern0pt}{\isacharbraceright}{\kern0pt}\ {\isacharparenleft}{\kern0pt}\isactrlbold {\isadigit{0}}\ \isactrlbold {\isacharequal}{\kern0pt}\ \isactrlbold {\isadigit{1}}{\isacharparenright}{\kern0pt}}%
}%
\SNIP{Hybrids-Paper-Statements:thm:gtg-gml-nat+1-0}{%
\isakeywordONE{thm}\isamarkupfalse%
\ gtg{\isacharunderscore}{\kern0pt}gml{\isacharunderscore}{\kern0pt}nat%
\isanewline%
}%
\SNIP{Hybrids-Paper-Statements:thm:gtg-gml-nat+1-1}{%
\isa{\isaconst{PInf}\ {\isasymin}\ \isavar{gp}\ {\isasymLongrightarrow}\ \isaconst{gml{\isacharunderscore}{\kern0pt}nat}\ \isaconst{gzS}\ \isaconst{gzEq}\ \isaconst{gzMem}\ \isaconst{gzAll}\ {\isacharparenleft}{\kern0pt}\isaconst{wftx}\ \isaconst{gzE}{\isacharparenright}{\kern0pt}\ {\isacharparenleft}{\kern0pt}\isaconst{hstepx}\ \isaconst{gzE}{\isacharparenright}{\kern0pt}\ {\isacharparenleft}{\kern0pt}\isaconst{gtg{\isacharunderscore}{\kern0pt}ent}\ \isavar{gp}\ \isavar{lv}{\isacharparenright}{\kern0pt}\ \isaconst{gzEmp}\ \isaconst{gzPair}\ \isaconst{gzUni}\ \isaconst{gzPow}\ \isaconst{gzSep}\ \isaconst{gzRep}\ \isaconst{gzOmg}}%
}%
\SNIP{Hybrids-Paper-Statements:context:rga+8-0}{%
\isakeywordONE{context}\isamarkupfalse%
\ rga%
}%
\SNIP{Hybrids-Paper-Statements:thm:hyb1-sound+1-0}{%
\isakeywordONE{thm}\isamarkupfalse%
\ hyb{\isadigit{1}}{\isacharunderscore}{\kern0pt}sound%
\isanewline%
}%
\SNIP{Hybrids-Paper-Statements:thm:hyb1-sound+1-1}{%
\isa{\isaconst{gtg{\isacharunderscore}{\kern0pt}modelA}\ \isavar{mem}\ \isavar{memp}\ \isavar{mpair}\ \isavar{muni}\ \isavar{mpow}\ \isavar{mrep}\ \isavar{msep}\ \isavar{momg}\ \isavar{mch}\ \isavar{gzh}\ \isavar{gzv}\ {\isasymLongrightarrow}\ {\isasymnot}\ \isaconst{gtg{\isacharunderscore}{\kern0pt}ent}\ \isaconst{UNIV}\ \isaconst{TwA}\ {\isacharbraceleft}{\kern0pt}{\isacharbar}{\kern0pt}{\isacharbar}{\kern0pt}{\isacharbraceright}{\kern0pt}\ {\isacharparenleft}{\kern0pt}\isactrlbold {\isadigit{0}}\ \isactrlbold {\isacharequal}{\kern0pt}\ \isactrlbold {\isadigit{1}}{\isacharparenright}{\kern0pt}\isasep\isanewline%
}%
\SNIP{Hybrids-Paper-Statements:thm:hyb1-sound+1-2}{%
{\isasymlbrakk}\isaconst{gtg{\isacharunderscore}{\kern0pt}modelA}\ \isavar{mem}\ \isavar{memp}\ \isavar{mpair}\ \isavar{muni}\ \isavar{mpow}\ \isavar{mrep}\ \isavar{msep}\ \isavar{momg}\ \isavar{mch}\ \isavar{gzh}\ \isavar{gzv}{\isacharsemicolon}{\kern0pt}\ \isaconst{gzf{\isacharunderscore}{\kern0pt}evalO}\ \isavar{mem}\ \isavar{memp}\ \isavar{mpair}\ \isavar{muni}\ \isavar{mpow}\ \isavar{mrep}\ \isavar{msep}\ \isavar{momg}\ \isavar{mch}\ \isavar{gzh}\ \isavar{gzv}{\isacharsemicolon}{\kern0pt}\ \isaconst{gtg{\isacharunderscore}{\kern0pt}ent}\ \isaconst{UNIV}\ \isaconst{TwA}\ {\isacharbraceleft}{\kern0pt}{\isacharbar}{\kern0pt}{\isacharbar}{\kern0pt}{\isacharbraceright}{\kern0pt}\ \isavar{c}{\isacharsemicolon}{\kern0pt}\ \isaconst{wft}\ \isavar{c}{\isacharsemicolon}{\kern0pt}\ \isaconst{Syntax{\isacharunderscore}{\kern0pt}Term{\isachardot}{\kern0pt}closed}\ \isavar{c}{\isasymrbrakk}\ {\isasymLongrightarrow}\ \isaconst{omv}\ \isavar{c}\ {\isasymlbrace}\isaconst{True}{\isasymrbrace}}%
}%
\SNIP{Hybrids-Paper-Statements:thm:gpg-hf-consistent-rga+1-0}{%
\isakeywordONE{thm}\isamarkupfalse%
\ gpg{\isacharunderscore}{\kern0pt}hf{\isacharunderscore}{\kern0pt}consistent{\isacharunderscore}{\kern0pt}rga%
\isanewline%
}%
\SNIP{Hybrids-Paper-Statements:thm:gpg-hf-consistent-rga+1-1}{%
\isa{\isaconst{gzf{\isacharunderscore}{\kern0pt}le}\ \isavar{gp}\ {\isacharbraceleft}{\kern0pt}\isaconst{PNind}{\isacharcomma}{\kern0pt}\ \isaconst{PFound}{\isacharbraceright}{\kern0pt}\ {\isasymLongrightarrow}\ {\isasymnot}\ \isaconst{gzf{\isacharunderscore}{\kern0pt}ent}\ \isavar{gp}\ {\isacharbraceleft}{\kern0pt}{\isacharbar}{\kern0pt}{\isacharbar}{\kern0pt}{\isacharbraceright}{\kern0pt}\ {\isacharparenleft}{\kern0pt}\isactrlbold {\isadigit{0}}\ \isactrlbold {\isacharequal}{\kern0pt}\ \isactrlbold {\isadigit{1}}{\isacharparenright}{\kern0pt}}%
}%
\SNIP{Hybrids-Paper-Statements:context:gzf-eval+3-0}{%
\isakeywordONE{context}\isamarkupfalse%
\ gzf{\isacharunderscore}{\kern0pt}eval%
}%
\SNIP{Hybrids-Paper-Statements:thm:hyb1-sound-full+1-0}{%
\isakeywordONE{thm}\isamarkupfalse%
\ hyb{\isadigit{1}}{\isacharunderscore}{\kern0pt}sound{\isacharunderscore}{\kern0pt}full%
\isanewline%
}%
\SNIP{Hybrids-Paper-Statements:thm:hyb1-sound-full+1-1}{%
\isa{{\isasymlbrakk}\isaconst{full{\isacharunderscore}{\kern0pt}zf{\isacharunderscore}{\kern0pt}model}\ \isavar{mem}\ \isavar{memp}\ \isavar{mpair}\ \isavar{muni}\ \isavar{mpow}\ \isavar{mrep}\ \isavar{msep}\ \isavar{mch}\ \isavar{momg}{\isacharsemicolon}{\kern0pt}\ \isaconst{gtg{\isacharunderscore}{\kern0pt}axA}\ \isavar{mem}{\isasymrbrakk}\ {\isasymLongrightarrow}\ {\isasymnot}\ \isaconst{gtg{\isacharunderscore}{\kern0pt}ent}\ \isaconst{UNIV}\ \isaconst{TwA}\ {\isacharbraceleft}{\kern0pt}{\isacharbar}{\kern0pt}{\isacharbar}{\kern0pt}{\isacharbraceright}{\kern0pt}\ {\isacharparenleft}{\kern0pt}\isactrlbold {\isadigit{0}}\ \isactrlbold {\isacharequal}{\kern0pt}\ \isactrlbold {\isadigit{1}}{\isacharparenright}{\kern0pt}\isasep\isanewline%
}%
\SNIP{Hybrids-Paper-Statements:thm:hyb1-sound-full+1-2}{%
{\isasymlbrakk}\isaconst{full{\isacharunderscore}{\kern0pt}zf{\isacharunderscore}{\kern0pt}model}\ \isavar{mem}\ \isavar{memp}\ \isavar{mpair}\ \isavar{muni}\ \isavar{mpow}\ \isavar{mrep}\ \isavar{msep}\ \isavar{mch}\ \isavar{momg}{\isacharsemicolon}{\kern0pt}\ \isaconst{gtg{\isacharunderscore}{\kern0pt}axA}\ \isavar{mem}{\isacharsemicolon}{\kern0pt}\ \isaconst{gtg{\isacharunderscore}{\kern0pt}ent}\ \isaconst{UNIV}\ \isaconst{TwA}\ {\isacharbraceleft}{\kern0pt}{\isacharbar}{\kern0pt}{\isacharbar}{\kern0pt}{\isacharbraceright}{\kern0pt}\ \isavar{c}{\isacharsemicolon}{\kern0pt}\ \isaconst{wft}\ \isavar{c}{\isacharsemicolon}{\kern0pt}\ \isaconst{Syntax{\isacharunderscore}{\kern0pt}Term{\isachardot}{\kern0pt}closed}\ \isavar{c}{\isasymrbrakk}\ {\isasymLongrightarrow}\ \isaconst{omv}\ \isavar{c}\ {\isasymlbrace}\isaconst{True}{\isasymrbrace}}%
}%
\SNIP{Hybrids-Paper-Statements:context:gtg-modelA+1-0}{%
\isakeywordONE{context}\isamarkupfalse%
\ gtg{\isacharunderscore}{\kern0pt}modelA%
}%
\SNIP{Hybrids-Paper-Statements:thm:gtgA-arith-true+1-0}{%
\isakeywordONE{thm}\isamarkupfalse%
\ gtgA{\isacharunderscore}{\kern0pt}arith{\isacharunderscore}{\kern0pt}true%
\isanewline%
}%
\SNIP{Hybrids-Paper-Statements:thm:gtgA-arith-true+1-1}{%
\isa{{\isasymlbrakk}\isaconst{gtg{\isacharunderscore}{\kern0pt}modelA}\ \isavar{mem}\ \isavar{memp}\ \isavar{mpair}\ \isavar{muni}\ \isavar{mpow}\ \isavar{mrep}\ \isavar{msep}\ \isavar{momg}\ \isavar{mch}\ \isavar{gzh}\ \isavar{gzv}{\isacharsemicolon}{\kern0pt}\ \isaconst{gzf{\isacharunderscore}{\kern0pt}evalO}\ \isavar{mem}\ \isavar{memp}\ \isavar{mpair}\ \isavar{muni}\ \isavar{mpow}\ \isavar{mrep}\ \isavar{msep}\ \isavar{momg}\ \isavar{mch}\ \isavar{gzh}\ \isavar{gzv}{\isacharsemicolon}{\kern0pt}\ \isaconst{gtg{\isacharunderscore}{\kern0pt}ent}\ \isavar{gp}\ \isavar{lv}\ {\isacharbraceleft}{\kern0pt}{\isacharbar}{\kern0pt}{\isacharbar}{\kern0pt}{\isacharbraceright}{\kern0pt}\ \isavar{c}{\isacharsemicolon}{\kern0pt}\ \isaconst{wft}\ \isavar{c}{\isacharsemicolon}{\kern0pt}\ \isaconst{Syntax{\isacharunderscore}{\kern0pt}Term{\isachardot}{\kern0pt}closed}\ \isavar{c}{\isasymrbrakk}\ {\isasymLongrightarrow}\ \isaconst{omv}\ \isavar{c}\ {\isasymlbrace}\isaconst{True}{\isasymrbrace}}%
}%
\SNIP{Hybrids-Paper-Statements:setup:c8ca30e4bbd94eae-0-0}{%
hps{\isacharunderscore}{\kern0pt}prefer\ {\isacharbrackleft}{\kern0pt}{\isachardoublequote}{\kern0pt}gma{\isacharunderscore}{\kern0pt}ex{\isacharunderscore}{\kern0pt}A{\isadigit{0}}{\isachardoublequote}{\kern0pt}{\isacharcomma}{\kern0pt}\ {\isachardoublequote}{\kern0pt}gpg{\isacharunderscore}{\kern0pt}ctl{\isacharunderscore}{\kern0pt}idf{\isachardoublequote}{\kern0pt}{\isacharcomma}{\kern0pt}\ {\isachardoublequote}{\kern0pt}gmd{\isacharunderscore}{\kern0pt}NN{\isachardoublequote}{\kern0pt}{\isacharbrackright}{\kern0pt}%
}%
\SNIP{Hybrids-Paper-Statements:setup:c8ca30e4bbd94eae-0}{%
\isakeywordONE{setup}\isamarkupfalse%
\ {\Cartouche{Hybrids-Paper-Statements:setup:c8ca30e4bbd94eae}{0}{0}}%
\endisatagML
{\isafoldML}%
\isadelimML%
}%
\SNIP{Hybrids-Paper-Statements:context:rga+9-0}{%
\isakeywordONE{context}\isamarkupfalse%
\ rga%
}%
\SNIP{Hybrids-Paper-Statements:thm:gmd-D-eq+1-0}{%
\isakeywordONE{thm}\isamarkupfalse%
\ gmd{\isacharunderscore}{\kern0pt}D{\isacharunderscore}{\kern0pt}eq%
\isanewline%
}%
\SNIP{Hybrids-Paper-Statements:thm:gmd-D-eq+1-1}{%
\isa{\isaconst{gml{\isacharunderscore}{\kern0pt}der}\ {\isacharparenleft}{\kern0pt}\isaconst{JElEq}\ {\isacharbrackleft}{\kern0pt}{\isacharbrackright}{\kern0pt}\ {\isacharparenleft}{\kern0pt}\isaconst{gmlApp}\ \isaconst{gmdD}\ {\isacharparenleft}{\kern0pt}\isaconst{gmd{\isacharunderscore}{\kern0pt}num}\ \isavar{m}{\isacharparenright}{\kern0pt}{\isacharparenright}{\kern0pt}\ {\isacharparenleft}{\kern0pt}\isaconst{gmd{\isacharunderscore}{\kern0pt}num}\ {\isacharparenleft}{\kern0pt}\isaconst{fgwD}\ \isavar{m}{\isacharparenright}{\kern0pt}{\isacharparenright}{\kern0pt}\ \isaconst{gmlNat}{\isacharparenright}{\kern0pt}}%
}%
\SNIP{Hybrids-Paper-Statements:thm:gmd-D-tm+1-0}{%
\isakeywordONE{thm}\isamarkupfalse%
\ gmd{\isacharunderscore}{\kern0pt}D{\isacharunderscore}{\kern0pt}tm%
\isanewline%
}%
\SNIP{Hybrids-Paper-Statements:thm:gmd-D-tm+1-1}{%
\isa{\isaconst{gtm{\isacharunderscore}{\kern0pt}gnv}\ {\isacharparenleft}{\kern0pt}\isaconst{gmlApp}\ \isaconst{gmdD}\ {\isacharparenleft}{\kern0pt}\isaconst{gtm{\isacharunderscore}{\kern0pt}num}\ \isavar{m}{\isacharparenright}{\kern0pt}{\isacharparenright}{\kern0pt}\ {\isacharparenleft}{\kern0pt}\isaconst{fgwD}\ \isavar{m}{\isacharparenright}{\kern0pt}}%
}%
\SNIP{Hybrids-Paper-Statements:thm:gmd-D-red+1-0}{%
\isakeywordONE{thm}\isamarkupfalse%
\ gmd{\isacharunderscore}{\kern0pt}D{\isacharunderscore}{\kern0pt}red%
\isanewline%
}%
\SNIP{Hybrids-Paper-Statements:thm:gmd-D-red+1-1}{%
\isa{\isaconst{gtm{\isacharunderscore}{\kern0pt}gstS}\isactrlsup {\isacharasterisk}{\kern0pt}\isactrlsup {\isacharasterisk}{\kern0pt}\ {\isacharparenleft}{\kern0pt}\isaconst{gmlApp}\ \isaconst{gmdD}\ {\isacharparenleft}{\kern0pt}\isaconst{gtm{\isacharunderscore}{\kern0pt}num}\ \isavar{m}{\isacharparenright}{\kern0pt}{\isacharparenright}{\kern0pt}\ {\isacharparenleft}{\kern0pt}\isaconst{gtm{\isacharunderscore}{\kern0pt}num}\ {\isacharparenleft}{\kern0pt}\isaconst{fgwD}\ \isavar{m}{\isacharparenright}{\kern0pt}{\isacharparenright}{\kern0pt}}%
}%
\SNIP{Hybrids-Paper-Statements:thm:gmd-inst+1-0}{%
\isakeywordONE{thm}\isamarkupfalse%
\ gmd{\isacharunderscore}{\kern0pt}inst%
\isanewline%
}%
\SNIP{Hybrids-Paper-Statements:thm:gmd-inst+1-1}{%
\isa{{\isasymemptyset}\ {\isasymturnstile}\ \isaconst{dper}\ \isaconst{DN}\ {\isacharparenleft}{\kern0pt}\isaconst{cmApp}\ {\isacharparenleft}{\kern0pt}\isaconst{gmkC}\ {\isacharparenleft}{\kern0pt}\isaconst{gms{\isacharunderscore}{\kern0pt}erO}\ \isaconst{gmdD}{\isacharparenright}{\kern0pt}\ {\isacharbrackleft}{\kern0pt}{\isacharbrackright}{\kern0pt}{\isacharparenright}{\kern0pt}\ {\isacharparenleft}{\kern0pt}\isaconst{cmNum}\ {\isacharparenleft}{\kern0pt}\isactrlbold n\isavar{m}{\isacharparenright}{\kern0pt}{\isacharparenright}{\kern0pt}{\isacharparenright}{\kern0pt}\ {\isacharparenleft}{\kern0pt}\isaconst{cmApp}\ {\isacharparenleft}{\kern0pt}\isaconst{gmkC}\ {\isacharparenleft}{\kern0pt}\isaconst{gms{\isacharunderscore}{\kern0pt}erO}\ \isaconst{gmdD}{\isacharparenright}{\kern0pt}\ {\isacharbrackleft}{\kern0pt}{\isacharbrackright}{\kern0pt}{\isacharparenright}{\kern0pt}\ {\isacharparenleft}{\kern0pt}\isaconst{cmNum}\ {\isacharparenleft}{\kern0pt}\isactrlbold n\isavar{m}{\isacharparenright}{\kern0pt}{\isacharparenright}{\kern0pt}{\isacharparenright}{\kern0pt}}%
}%
\SNIP{Hybrids-Paper-Statements:thm:gmd-true+1-0}{%
\isakeywordONE{thm}\isamarkupfalse%
\ gmd{\isacharunderscore}{\kern0pt}true%
\isanewline%
}%
\SNIP{Hybrids-Paper-Statements:thm:gmd-true+1-1}{%
\isa{\isaconst{omv}\ {\isacharparenleft}{\kern0pt}\isactrlbold A\ \isactrlbold {\isasymcdot}\ {\isacharparenleft}{\kern0pt}\isactrlbold {\isasymlambda}\isaconst{dper}\ \isaconst{DN}\ {\isacharparenleft}{\kern0pt}\isaconst{cmApp}\ {\isacharparenleft}{\kern0pt}\isaconst{gmkC}\ {\isacharparenleft}{\kern0pt}\isaconst{gms{\isacharunderscore}{\kern0pt}erO}\ \isaconst{gmdD}{\isacharparenright}{\kern0pt}\ {\isacharbrackleft}{\kern0pt}{\isacharbrackright}{\kern0pt}{\isacharparenright}{\kern0pt}\ {\isacharparenleft}{\kern0pt}\isaconst{cmNum}\ \isactrlbold v\isactrlsub {\isadigit{0}}{\isacharparenright}{\kern0pt}{\isacharparenright}{\kern0pt}\ {\isacharparenleft}{\kern0pt}\isaconst{cmApp}\ {\isacharparenleft}{\kern0pt}\isaconst{gmkC}\ {\isacharparenleft}{\kern0pt}\isaconst{gms{\isacharunderscore}{\kern0pt}erO}\ \isaconst{gmdD}{\isacharparenright}{\kern0pt}\ {\isacharbrackleft}{\kern0pt}{\isacharbrackright}{\kern0pt}{\isacharparenright}{\kern0pt}\ {\isacharparenleft}{\kern0pt}\isaconst{cmNum}\ \isactrlbold v\isactrlsub {\isadigit{0}}{\isacharparenright}{\kern0pt}{\isacharparenright}{\kern0pt}{\isacharparenright}{\kern0pt}{\isacharparenright}{\kern0pt}\ {\isasymlbrace}\isaconst{True}{\isasymrbrace}}%
}%
\SNIP{Hybrids-Paper-Statements:thm:gmd-codeval+1-0}{%
\isakeywordONE{thm}\isamarkupfalse%
\ gmd{\isacharunderscore}{\kern0pt}codeval%
\isanewline%
}%
\SNIP{Hybrids-Paper-Statements:thm:gmd-codeval+1-1}{%
\isa{{\isasymemptyset}\ {\isasymturnstile}\ \isaconst{cmVal}\ {\isacharparenleft}{\kern0pt}\isaconst{cmApp}\ {\isacharparenleft}{\kern0pt}\isaconst{gmkC}\ {\isacharparenleft}{\kern0pt}\isaconst{gms{\isacharunderscore}{\kern0pt}erO}\ \isaconst{gmdD}{\isacharparenright}{\kern0pt}\ {\isacharbrackleft}{\kern0pt}{\isacharbrackright}{\kern0pt}{\isacharparenright}{\kern0pt}\ {\isacharparenleft}{\kern0pt}\isaconst{cmNum}\ {\isacharparenleft}{\kern0pt}\isactrlbold n\isavar{m}{\isacharparenright}{\kern0pt}{\isacharparenright}{\kern0pt}{\isacharparenright}{\kern0pt}\ {\isacharparenleft}{\kern0pt}\isactrlbold n\isaconst{fgwD}\ \isavar{m}{\isacharparenright}{\kern0pt}}%
}%
\SNIP{Hybrids-Paper-Statements:thm:gmd-codeval-any+1-0}{%
\isakeywordONE{thm}\isamarkupfalse%
\ gmd{\isacharunderscore}{\kern0pt}codeval{\isacharunderscore}{\kern0pt}any%
\isanewline%
}%
\SNIP{Hybrids-Paper-Statements:thm:gmd-codeval-any+1-1}{%
\isa{{\isasymlbrakk}\isaconst{gml{\isacharunderscore}{\kern0pt}der}\ {\isacharparenleft}{\kern0pt}\isaconst{JEl}\ {\isacharbrackleft}{\kern0pt}{\isacharbrackright}{\kern0pt}\ \isavar{f}\ \isaconst{gmd{\isacharunderscore}{\kern0pt}NN}{\isacharparenright}{\kern0pt}{\isacharsemicolon}{\kern0pt}\ \isaconst{gml{\isacharunderscore}{\kern0pt}der}\ {\isacharparenleft}{\kern0pt}\isaconst{JElEq}\ {\isacharbrackleft}{\kern0pt}{\isacharbrackright}{\kern0pt}\ {\isacharparenleft}{\kern0pt}\isaconst{gmlApp}\ \isavar{f}\ {\isacharparenleft}{\kern0pt}\isaconst{gmd{\isacharunderscore}{\kern0pt}num}\ \isavar{m}{\isacharparenright}{\kern0pt}{\isacharparenright}{\kern0pt}\ {\isacharparenleft}{\kern0pt}\isaconst{gmd{\isacharunderscore}{\kern0pt}num}\ \isavar{n}{\isacharparenright}{\kern0pt}\ \isaconst{gmlNat}{\isacharparenright}{\kern0pt}{\isasymrbrakk}\ {\isasymLongrightarrow}\ {\isasymemptyset}\ {\isasymturnstile}\ \isaconst{cmVal}\ {\isacharparenleft}{\kern0pt}\isaconst{cmApp}\ {\isacharparenleft}{\kern0pt}\isaconst{gmkC}\ {\isacharparenleft}{\kern0pt}\isaconst{gms{\isacharunderscore}{\kern0pt}erO}\ \isavar{f}{\isacharparenright}{\kern0pt}\ {\isacharbrackleft}{\kern0pt}{\isacharbrackright}{\kern0pt}{\isacharparenright}{\kern0pt}\ {\isacharparenleft}{\kern0pt}\isaconst{cmNum}\ {\isacharparenleft}{\kern0pt}\isactrlbold n\isavar{m}{\isacharparenright}{\kern0pt}{\isacharparenright}{\kern0pt}{\isacharparenright}{\kern0pt}\ {\isacharparenleft}{\kern0pt}\isactrlbold n\isavar{n}{\isacharparenright}{\kern0pt}}%
}%
\SNIP{Hybrids-Paper-Statements:thm:gmd-tot-closed+1-0}{%
\isakeywordONE{thm}\isamarkupfalse%
\ gmd{\isacharunderscore}{\kern0pt}tot{\isacharunderscore}{\kern0pt}closed%
\isanewline%
}%
\SNIP{Hybrids-Paper-Statements:thm:gmd-tot-closed+1-1}{%
\isa{\isaconst{Syntax{\isacharunderscore}{\kern0pt}Term{\isachardot}{\kern0pt}closed}\ {\isacharparenleft}{\kern0pt}\isactrlbold A\ \isactrlbold {\isasymcdot}\ {\isacharparenleft}{\kern0pt}\isactrlbold {\isasymlambda}\isaconst{dper}\ \isaconst{DN}\ {\isacharparenleft}{\kern0pt}\isaconst{cmApp}\ {\isacharparenleft}{\kern0pt}\isaconst{gmkC}\ \isavar{t}\ {\isacharbrackleft}{\kern0pt}{\isacharbrackright}{\kern0pt}{\isacharparenright}{\kern0pt}\ {\isacharparenleft}{\kern0pt}\isaconst{cmNum}\ \isactrlbold v\isactrlsub {\isadigit{0}}{\isacharparenright}{\kern0pt}{\isacharparenright}{\kern0pt}\ {\isacharparenleft}{\kern0pt}\isaconst{cmApp}\ {\isacharparenleft}{\kern0pt}\isaconst{gmkC}\ \isavar{t}\ {\isacharbrackleft}{\kern0pt}{\isacharbrackright}{\kern0pt}{\isacharparenright}{\kern0pt}\ {\isacharparenleft}{\kern0pt}\isaconst{cmNum}\ \isactrlbold v\isactrlsub {\isadigit{0}}{\isacharparenright}{\kern0pt}{\isacharparenright}{\kern0pt}{\isacharparenright}{\kern0pt}{\isacharparenright}{\kern0pt}}%
}%
\SNIP{Hybrids-Paper-Statements:thm:gmd-not-tot+1-0}{%
\isakeywordONE{thm}\isamarkupfalse%
\ gmd{\isacharunderscore}{\kern0pt}not{\isacharunderscore}{\kern0pt}tot%
\isanewline%
}%
\SNIP{Hybrids-Paper-Statements:thm:gmd-not-tot+1-1}{%
\isa{{\isasymnot}\ {\isasymemptyset}\ {\isasymturnstile}\ \isactrlbold A\ \isactrlbold {\isasymcdot}\ {\isacharparenleft}{\kern0pt}\isactrlbold {\isasymlambda}\isaconst{dper}\ \isaconst{DN}\ {\isacharparenleft}{\kern0pt}\isaconst{cmApp}\ {\isacharparenleft}{\kern0pt}\isaconst{gmkC}\ {\isacharparenleft}{\kern0pt}\isaconst{gms{\isacharunderscore}{\kern0pt}erO}\ \isaconst{gmdD}{\isacharparenright}{\kern0pt}\ {\isacharbrackleft}{\kern0pt}{\isacharbrackright}{\kern0pt}{\isacharparenright}{\kern0pt}\ {\isacharparenleft}{\kern0pt}\isaconst{cmNum}\ \isactrlbold v\isactrlsub {\isadigit{0}}{\isacharparenright}{\kern0pt}{\isacharparenright}{\kern0pt}\ {\isacharparenleft}{\kern0pt}\isaconst{cmApp}\ {\isacharparenleft}{\kern0pt}\isaconst{gmkC}\ {\isacharparenleft}{\kern0pt}\isaconst{gms{\isacharunderscore}{\kern0pt}erO}\ \isaconst{gmdD}{\isacharparenright}{\kern0pt}\ {\isacharbrackleft}{\kern0pt}{\isacharbrackright}{\kern0pt}{\isacharparenright}{\kern0pt}\ {\isacharparenleft}{\kern0pt}\isaconst{cmNum}\ \isactrlbold v\isactrlsub {\isadigit{0}}{\isacharparenright}{\kern0pt}{\isacharparenright}{\kern0pt}{\isacharparenright}{\kern0pt}}%
}%
\SNIP{Hybrids-Paper-Statements:thm:gmd-not-tot-any+1-0}{%
\isakeywordONE{thm}\isamarkupfalse%
\ gmd{\isacharunderscore}{\kern0pt}not{\isacharunderscore}{\kern0pt}tot{\isacharunderscore}{\kern0pt}any%
\isanewline%
}%
\SNIP{Hybrids-Paper-Statements:thm:gmd-not-tot-any+1-1}{%
\isa{{\isasymlbrakk}\isaconst{gml{\isacharunderscore}{\kern0pt}der}\ {\isacharparenleft}{\kern0pt}\isaconst{JEl}\ {\isacharbrackleft}{\kern0pt}{\isacharbrackright}{\kern0pt}\ \isavar{f}\ \isaconst{gmd{\isacharunderscore}{\kern0pt}NN}{\isacharparenright}{\kern0pt}{\isacharsemicolon}{\kern0pt}\ {\isasymAnd}\isabound{m}{\isachardot}{\kern0pt}\ \isaconst{gml{\isacharunderscore}{\kern0pt}der}\ {\isacharparenleft}{\kern0pt}\isaconst{JElEq}\ {\isacharbrackleft}{\kern0pt}{\isacharbrackright}{\kern0pt}\ {\isacharparenleft}{\kern0pt}\isaconst{gmlApp}\ \isavar{f}\ {\isacharparenleft}{\kern0pt}\isaconst{gmd{\isacharunderscore}{\kern0pt}num}\ \isabound{m}{\isacharparenright}{\kern0pt}{\isacharparenright}{\kern0pt}\ {\isacharparenleft}{\kern0pt}\isaconst{gmd{\isacharunderscore}{\kern0pt}num}\ {\isacharparenleft}{\kern0pt}\isaconst{fgwD}\ \isabound{m}{\isacharparenright}{\kern0pt}{\isacharparenright}{\kern0pt}\ \isaconst{gmlNat}{\isacharparenright}{\kern0pt}{\isasymrbrakk}\ {\isasymLongrightarrow}\ {\isasymnot}\ {\isasymemptyset}\ {\isasymturnstile}\ \isactrlbold A\ \isactrlbold {\isasymcdot}\ {\isacharparenleft}{\kern0pt}\isactrlbold {\isasymlambda}\isaconst{dper}\ \isaconst{DN}\ {\isacharparenleft}{\kern0pt}\isaconst{cmApp}\ {\isacharparenleft}{\kern0pt}\isaconst{gmkC}\ {\isacharparenleft}{\kern0pt}\isaconst{gms{\isacharunderscore}{\kern0pt}erO}\ \isavar{f}{\isacharparenright}{\kern0pt}\ {\isacharbrackleft}{\kern0pt}{\isacharbrackright}{\kern0pt}{\isacharparenright}{\kern0pt}\ {\isacharparenleft}{\kern0pt}\isaconst{cmNum}\ \isactrlbold v\isactrlsub {\isadigit{0}}{\isacharparenright}{\kern0pt}{\isacharparenright}{\kern0pt}\ {\isacharparenleft}{\kern0pt}\isaconst{cmApp}\ {\isacharparenleft}{\kern0pt}\isaconst{gmkC}\ {\isacharparenleft}{\kern0pt}\isaconst{gms{\isacharunderscore}{\kern0pt}erO}\ \isavar{f}{\isacharparenright}{\kern0pt}\ {\isacharbrackleft}{\kern0pt}{\isacharbrackright}{\kern0pt}{\isacharparenright}{\kern0pt}\ {\isacharparenleft}{\kern0pt}\isaconst{cmNum}\ \isactrlbold v\isactrlsub {\isadigit{0}}{\isacharparenright}{\kern0pt}{\isacharparenright}{\kern0pt}{\isacharparenright}{\kern0pt}}%
}%
\SNIP{Hybrids-Paper-Statements:thm:gmd-host-tot+1-0}{%
\isakeywordONE{thm}\isamarkupfalse%
\ gmd{\isacharunderscore}{\kern0pt}host{\isacharunderscore}{\kern0pt}tot%
\isanewline%
}%
\SNIP{Hybrids-Paper-Statements:thm:gmd-host-tot+1-1}{%
\isa{\isaconst{grk{\isacharunderscore}{\kern0pt}ent}\ {\isasymemptyset}\ {\isacharparenleft}{\kern0pt}\isactrlbold A\ \isactrlbold {\isasymcdot}\ {\isacharparenleft}{\kern0pt}\isactrlbold {\isasymlambda}\isaconst{dper}\ \isaconst{DN}\ {\isacharparenleft}{\kern0pt}\isaconst{cmApp}\ {\isacharparenleft}{\kern0pt}\isaconst{gmkC}\ {\isacharparenleft}{\kern0pt}\isaconst{gms{\isacharunderscore}{\kern0pt}erO}\ \isaconst{gmdD}{\isacharparenright}{\kern0pt}\ {\isacharbrackleft}{\kern0pt}{\isacharbrackright}{\kern0pt}{\isacharparenright}{\kern0pt}\ {\isacharparenleft}{\kern0pt}\isaconst{cmNum}\ \isactrlbold v\isactrlsub {\isadigit{0}}{\isacharparenright}{\kern0pt}{\isacharparenright}{\kern0pt}\ {\isacharparenleft}{\kern0pt}\isaconst{cmApp}\ {\isacharparenleft}{\kern0pt}\isaconst{gmkC}\ {\isacharparenleft}{\kern0pt}\isaconst{gms{\isacharunderscore}{\kern0pt}erO}\ \isaconst{gmdD}{\isacharparenright}{\kern0pt}\ {\isacharbrackleft}{\kern0pt}{\isacharbrackright}{\kern0pt}{\isacharparenright}{\kern0pt}\ {\isacharparenleft}{\kern0pt}\isaconst{cmNum}\ \isactrlbold v\isactrlsub {\isadigit{0}}{\isacharparenright}{\kern0pt}{\isacharparenright}{\kern0pt}{\isacharparenright}{\kern0pt}{\isacharparenright}{\kern0pt}}%
}%
\SNIP{Hybrids-Paper-Statements:thm:gmd-not-conservative+1-0}{%
\isakeywordONE{thm}\isamarkupfalse%
\ gmd{\isacharunderscore}{\kern0pt}not{\isacharunderscore}{\kern0pt}conservative%
\isanewline%
}%
\SNIP{Hybrids-Paper-Statements:thm:gmd-not-conservative+1-1}{%
\isa{{\isasymexists}\isabound{{\isasymphi}}{\isachardot}{\kern0pt}\ \isaconst{wft}\ \isabound{{\isasymphi}}\ {\isasymand}\ \isaconst{Syntax{\isacharunderscore}{\kern0pt}Term{\isachardot}{\kern0pt}closed}\ \isabound{{\isasymphi}}\ {\isasymand}\ \isaconst{grk{\isacharunderscore}{\kern0pt}ent}\ {\isasymemptyset}\ \isabound{{\isasymphi}}\ {\isasymand}\ {\isasymnot}\ {\isasymemptyset}\ {\isasymturnstile}\ \isabound{{\isasymphi}}}%
}%
\SNIP{Hybrids-Paper-Statements:thm:gmd-not-all-fun+1-0}{%
\isakeywordONE{thm}\isamarkupfalse%
\ gmd{\isacharunderscore}{\kern0pt}not{\isacharunderscore}{\kern0pt}all{\isacharunderscore}{\kern0pt}fun%
\isanewline%
}%
\SNIP{Hybrids-Paper-Statements:thm:gmd-not-all-fun+1-1}{%
\isa{{\isasymnot}\ {\isacharparenleft}{\kern0pt}{\isasymforall}\isabound{f}{\isachardot}{\kern0pt}\ \isaconst{gml{\isacharunderscore}{\kern0pt}der}\ {\isacharparenleft}{\kern0pt}\isaconst{JEl}\ {\isacharbrackleft}{\kern0pt}{\isacharbrackright}{\kern0pt}\ \isabound{f}\ \isaconst{gmd{\isacharunderscore}{\kern0pt}NN}{\isacharparenright}{\kern0pt}\ {\isasymlongrightarrow}\ {\isasymemptyset}\ {\isasymturnstile}\ \isactrlbold A\ \isactrlbold {\isasymcdot}\ {\isacharparenleft}{\kern0pt}\isactrlbold {\isasymlambda}\isaconst{dper}\ \isaconst{DN}\ {\isacharparenleft}{\kern0pt}\isaconst{cmApp}\ {\isacharparenleft}{\kern0pt}\isaconst{gmkC}\ {\isacharparenleft}{\kern0pt}\isaconst{gms{\isacharunderscore}{\kern0pt}erO}\ \isabound{f}{\isacharparenright}{\kern0pt}\ {\isacharbrackleft}{\kern0pt}{\isacharbrackright}{\kern0pt}{\isacharparenright}{\kern0pt}\ {\isacharparenleft}{\kern0pt}\isaconst{cmNum}\ \isactrlbold v\isactrlsub {\isadigit{0}}{\isacharparenright}{\kern0pt}{\isacharparenright}{\kern0pt}\ {\isacharparenleft}{\kern0pt}\isaconst{cmApp}\ {\isacharparenleft}{\kern0pt}\isaconst{gmkC}\ {\isacharparenleft}{\kern0pt}\isaconst{gms{\isacharunderscore}{\kern0pt}erO}\ \isabound{f}{\isacharparenright}{\kern0pt}\ {\isacharbrackleft}{\kern0pt}{\isacharbrackright}{\kern0pt}{\isacharparenright}{\kern0pt}\ {\isacharparenleft}{\kern0pt}\isaconst{cmNum}\ \isactrlbold v\isactrlsub {\isadigit{0}}{\isacharparenright}{\kern0pt}{\isacharparenright}{\kern0pt}{\isacharparenright}{\kern0pt}{\isacharparenright}{\kern0pt}}%
}%
\SNIP{Hybrids-Paper-Statements:thm:gmd-not-pos+1-0}{%
\isakeywordONE{thm}\isamarkupfalse%
\ gmd{\isacharunderscore}{\kern0pt}not{\isacharunderscore}{\kern0pt}pos%
\isanewline%
}%
\SNIP{Hybrids-Paper-Statements:thm:gmd-not-pos+1-1}{%
\isa{{\isasymnot}\ \isaconst{gml{\isacharunderscore}{\kern0pt}derP}\ {\isacharparenleft}{\kern0pt}\isaconst{JEl}\ {\isacharbrackleft}{\kern0pt}{\isacharbrackright}{\kern0pt}\ \isaconst{gmdD}\ \isaconst{gmd{\isacharunderscore}{\kern0pt}NN}{\isacharparenright}{\kern0pt}}%
}%
\SNIP{Hybrids-Paper-Statements:thm:gmd-not-pos-any+1-0}{%
\isakeywordONE{thm}\isamarkupfalse%
\ gmd{\isacharunderscore}{\kern0pt}not{\isacharunderscore}{\kern0pt}pos{\isacharunderscore}{\kern0pt}any%
\isanewline%
}%
\SNIP{Hybrids-Paper-Statements:thm:gmd-not-pos-any+1-1}{%
\isa{{\isasymlbrakk}\isaconst{gml{\isacharunderscore}{\kern0pt}der}\ {\isacharparenleft}{\kern0pt}\isaconst{JEl}\ {\isacharbrackleft}{\kern0pt}{\isacharbrackright}{\kern0pt}\ \isavar{f}\ \isaconst{gmd{\isacharunderscore}{\kern0pt}NN}{\isacharparenright}{\kern0pt}{\isacharsemicolon}{\kern0pt}\ {\isasymAnd}\isabound{m}{\isachardot}{\kern0pt}\ \isaconst{gml{\isacharunderscore}{\kern0pt}der}\ {\isacharparenleft}{\kern0pt}\isaconst{JElEq}\ {\isacharbrackleft}{\kern0pt}{\isacharbrackright}{\kern0pt}\ {\isacharparenleft}{\kern0pt}\isaconst{gmlApp}\ \isavar{f}\ {\isacharparenleft}{\kern0pt}\isaconst{gmd{\isacharunderscore}{\kern0pt}num}\ \isabound{m}{\isacharparenright}{\kern0pt}{\isacharparenright}{\kern0pt}\ {\isacharparenleft}{\kern0pt}\isaconst{gmd{\isacharunderscore}{\kern0pt}num}\ {\isacharparenleft}{\kern0pt}\isaconst{fgwD}\ \isabound{m}{\isacharparenright}{\kern0pt}{\isacharparenright}{\kern0pt}\ \isaconst{gmlNat}{\isacharparenright}{\kern0pt}{\isasymrbrakk}\ {\isasymLongrightarrow}\ {\isasymnot}\ \isaconst{gml{\isacharunderscore}{\kern0pt}derP}\ {\isacharparenleft}{\kern0pt}\isaconst{JEl}\ {\isacharbrackleft}{\kern0pt}{\isacharbrackright}{\kern0pt}\ \isavar{f}\ \isaconst{gmd{\isacharunderscore}{\kern0pt}NN}{\isacharparenright}{\kern0pt}}%
}%
\SNIP{Hybrids-Paper-Statements:thm:fgwD-def+1-0}{%
\isakeywordONE{thm}\isamarkupfalse%
\ fgwD{\isacharunderscore}{\kern0pt}def%
\isanewline%
}%
\SNIP{Hybrids-Paper-Statements:thm:fgwD-def+1-1}{%
\isa{\isaconst{fgwD}\ \isavar{m}\ {\isasymequiv}\ \isaconst{fgwF}\ {\isacharparenleft}{\kern0pt}\isaconst{vit}\ {\isacharparenleft}{\kern0pt}\isaconst{Suc}\ \isavar{m}{\isacharparenright}{\kern0pt}\ {\isacharparenleft}{\kern0pt}\isaconst{Suc}\ \isavar{m}{\isacharparenright}{\kern0pt}\ \isaconst{VZ}{\isacharparenright}{\kern0pt}\ \isavar{m}}%
}%
\SNIP{Hybrids-Paper-Statements:thm:fgw-D-not-tot+1-0}{%
\isakeywordONE{thm}\isamarkupfalse%
\ fgw{\isacharunderscore}{\kern0pt}D{\isacharunderscore}{\kern0pt}not{\isacharunderscore}{\kern0pt}tot%
\isanewline%
}%
\SNIP{Hybrids-Paper-Statements:thm:fgw-D-not-tot+1-1}{%
\isa{{\isasymnot}\ \isaconst{fgwTot}\ \isaconst{fgwD}}%
}%
\SNIP{Hybrids-Paper-Statements:thm:fgs-D-not-tot+1-0}{%
\isakeywordONE{thm}\isamarkupfalse%
\ fgs{\isacharunderscore}{\kern0pt}D{\isacharunderscore}{\kern0pt}not{\isacharunderscore}{\kern0pt}tot%
\isanewline%
}%
\SNIP{Hybrids-Paper-Statements:thm:fgs-D-not-tot+1-1}{%
\isa{{\isasymnot}\ {\isasymemptyset}\ {\isasymturnstile}\ \isactrlbold A\ \isactrlbold {\isasymcdot}\ {\isacharparenleft}{\kern0pt}\isactrlbold {\isasymlambda}{\isacharparenleft}{\kern0pt}\isaconst{fgsD}\ \isactrlbold {\isasymcdot}\ \isactrlbold v\isactrlsub {\isadigit{0}}\ \isactrlbold N{\isacharparenright}{\kern0pt}{\isacharparenright}{\kern0pt}}%
}%
\SNIP{Hybrids-Paper-Statements:thm:fgw-D-dom+1-0}{%
\isakeywordONE{thm}\isamarkupfalse%
\ fgw{\isacharunderscore}{\kern0pt}D{\isacharunderscore}{\kern0pt}dom%
\isanewline%
}%
\SNIP{Hybrids-Paper-Statements:thm:fgw-D-dom+1-1}{%
\isa{\isaconst{max}\ \isavar{j}\ \isavar{L}\ {\isasymle}\ \isavar{m}\ {\isasymLongrightarrow}\ \isaconst{fgwF}\ {\isacharparenleft}{\kern0pt}\isaconst{vit}\ \isavar{j}\ \isavar{L}\ \isaconst{VZ}{\isacharparenright}{\kern0pt}\ \isavar{m}\ {\isacharless}{\kern0pt}\ \isaconst{fgwD}\ \isavar{m}}%
}%
\SNIP{Hybrids-Paper-Statements:thm:fgw-pi2-bound-vit+1-0}{%
\isakeywordONE{thm}\isamarkupfalse%
\ fgw{\isacharunderscore}{\kern0pt}pi{\isadigit{2}}{\isacharunderscore}{\kern0pt}bound{\isacharunderscore}{\kern0pt}vit%
\isanewline%
}%
\SNIP{Hybrids-Paper-Statements:thm:fgw-pi2-bound-vit+1-1}{%
\isa{{\isasymemptyset}\ {\isasymturnstile}\ \isactrlbold A\ \isactrlbold {\isasymcdot}\ {\isacharparenleft}{\kern0pt}\isactrlbold {\isasymlambda}{\isacharparenleft}{\kern0pt}\isactrlbold {\isasymnot}\isactrlbold A\ \isactrlbold {\isasymcdot}\ \isavar{w}{\isacharparenright}{\kern0pt}{\isacharparenright}{\kern0pt}\ {\isasymLongrightarrow}\ {\isasymexists}\isabound{j}\ \isabound{L}{\isachardot}{\kern0pt}\ {\isasymforall}\isabound{m}{\isachardot}{\kern0pt}\ {\isasymexists}\isabound{v}{\isasymle}\isaconst{fgwF}\ {\isacharparenleft}{\kern0pt}\isaconst{vit}\ \isabound{j}\ \isabound{L}\ \isaconst{VZ}{\isacharparenright}{\kern0pt}\ \isabound{m}{\isachardot}{\kern0pt}\ \isaconst{omv}\ {\isacharparenleft}{\kern0pt}\isactrlbold {\isasymnot}\isaconst{bsub}\ {\isacharparenleft}{\kern0pt}\isactrlbold n\isabound{m}{\isacharparenright}{\kern0pt}\ \isavar{w}\ \isactrlbold {\isasymcdot}\ {\isacharparenleft}{\kern0pt}\isactrlbold n\isabound{v}{\isacharparenright}{\kern0pt}{\isacharparenright}{\kern0pt}\ {\isasymlbrace}\isaconst{True}{\isasymrbrace}}%
}%
\SNIP{Hybrids-Paper-Statements:setup:d240e7ab69198e4e-0-0}{%
hps{\isacharunderscore}{\kern0pt}prefer\ {\isacharbrackleft}{\kern0pt}{\isachardoublequote}{\kern0pt}gma{\isacharunderscore}{\kern0pt}ex{\isacharunderscore}{\kern0pt}A{\isadigit{0}}{\isachardoublequote}{\kern0pt}{\isacharcomma}{\kern0pt}\ {\isachardoublequote}{\kern0pt}gpg{\isacharunderscore}{\kern0pt}ctl{\isacharunderscore}{\kern0pt}idf{\isachardoublequote}{\kern0pt}{\isacharcomma}{\kern0pt}\ {\isachardoublequote}{\kern0pt}gpg{\isacharunderscore}{\kern0pt}ctl{\isacharunderscore}{\kern0pt}PiNN{\isachardoublequote}{\kern0pt}{\isacharbrackright}{\kern0pt}%
}%
\SNIP{Hybrids-Paper-Statements:setup:d240e7ab69198e4e-0}{%
\isakeywordONE{setup}\isamarkupfalse%
\ {\Cartouche{Hybrids-Paper-Statements:setup:d240e7ab69198e4e}{0}{0}}%
\endisatagML
{\isafoldML}%
\isadelimML
\endisadelimML%
}%
\SNIP{Hybrids-Paper-Statements:context:rga+10-0}{%
\isakeywordONE{context}\isamarkupfalse%
\ rga%
}%
\SNIP{Hybrids-Paper-Statements:thm:pgf-adr-open-iff-0}{%
\isakeywordONE{thm}\isamarkupfalse%
\ pgf{\isacharunderscore}{\kern0pt}adr{\isacharunderscore}{\kern0pt}open{\isacharunderscore}{\kern0pt}iff%
\isanewline%
}%
\SNIP{Hybrids-Paper-Statements:thm:pgf-adr-open-iff-1}{%
\isa{\isaconst{wft}\ \isavar{c}\ {\isasymLongrightarrow}\ \isaconst{prf{\isacharunderscore}{\kern0pt}derives{\isachardot}{\kern0pt}entails}\ \isaconst{adr{\isacharunderscore}{\kern0pt}derives}\ {\isasymemptyset}\ \isavar{c}\ {\isacharequal}{\kern0pt}\ {\isacharparenleft}{\kern0pt}{\isasymexists}\isabound{s}{\isachardot}{\kern0pt}\ \isaconst{gsem{\isachardot}{\kern0pt}gwosr}\ \isaconst{adr{\isacharunderscore}{\kern0pt}derives}\ \isabound{s}\ \isavar{c}\ {\isasymlbrace}\isaconst{True}{\isasymrbrace}{\isacharparenright}{\kern0pt}}%
}%
\SNIP{Hybrids-Paper-Statements:thm:pgf-adi-open-iff-0}{%
\isakeywordONE{thm}\isamarkupfalse%
\ pgf{\isacharunderscore}{\kern0pt}adi{\isacharunderscore}{\kern0pt}open{\isacharunderscore}{\kern0pt}iff%
\isanewline%
}%
\SNIP{Hybrids-Paper-Statements:thm:pgf-adi-open-iff-1}{%
\isa{\isaconst{wft}\ \isavar{c}\ {\isasymLongrightarrow}\ \isaconst{prf{\isacharunderscore}{\kern0pt}derives{\isachardot}{\kern0pt}entails}\ \isaconst{adi{\isacharunderscore}{\kern0pt}derives}\ {\isasymemptyset}\ \isavar{c}\ {\isacharequal}{\kern0pt}\ {\isacharparenleft}{\kern0pt}{\isasymexists}\isabound{s}{\isachardot}{\kern0pt}\ \isaconst{gsem{\isachardot}{\kern0pt}gwosr}\ \isaconst{adi{\isacharunderscore}{\kern0pt}derives}\ \isabound{s}\ \isavar{c}\ {\isasymlbrace}\isaconst{True}{\isasymrbrace}{\isacharparenright}{\kern0pt}}%
}%
\SNIP{Hybrids-Paper-Statements:thm:pgf-isCmp-iff-0}{%
\isakeywordONE{thm}\isamarkupfalse%
\ pgf{\isacharunderscore}{\kern0pt}isCmp{\isacharunderscore}{\kern0pt}iff%
\isanewline%
}%
\SNIP{Hybrids-Paper-Statements:thm:pgf-isCmp-iff-1}{%
\isa{\isaconst{pgfIsCmp}\ \isavar{t}\ {\isacharequal}{\kern0pt}\ {\isacharparenleft}{\kern0pt}{\isasymexists}\isabound{F}{\isachardot}{\kern0pt}\ \isavar{t}\ {\isacharequal}{\kern0pt}\ \isaconst{cmp}\ \isabound{F}{\isacharparenright}{\kern0pt}}%
}%
\SNIP{Hybrids-Paper-Statements:thm:n2pr-pgfIsCmpI-0}{%
\isakeywordONE{thm}\isamarkupfalse%
\ n{\isadigit{2}}pr{\isacharunderscore}{\kern0pt}pgfIsCmpI%
\isanewline%
}%
\SNIP{Hybrids-Paper-Statements:thm:n2pr-pgfIsCmpI-1}{%
\isa{\isaconst{n{\isadigit{2}}pr}\ {\isacharparenleft}{\kern0pt}{\isasymlambda}\isabound{x}\ \isabound{y}{\isachardot}{\kern0pt}\ {\isasymlbrace}\isavar{t}\ \isabound{x}\ \isabound{y}{\isasymrbrace}{\isacharparenright}{\kern0pt}\ {\isasymLongrightarrow}\ \isaconst{n{\isadigit{2}}pr}\ {\isacharparenleft}{\kern0pt}{\isasymlambda}\isabound{x}\ \isabound{y}{\isachardot}{\kern0pt}\ {\isasymlbrace}\isaconst{pgfIsCmp}\ {\isacharparenleft}{\kern0pt}\isavar{t}\ \isabound{x}\ \isabound{y}{\isacharparenright}{\kern0pt}{\isasymrbrace}{\isacharparenright}{\kern0pt}}%
}%
\SNIP{Hybrids-Paper-Statements:thm:pgf-n2pr-adr-derives-0}{%
\isakeywordONE{thm}\isamarkupfalse%
\ pgf{\isacharunderscore}{\kern0pt}n{\isadigit{2}}pr{\isacharunderscore}{\kern0pt}adr{\isacharunderscore}{\kern0pt}derives%
\isanewline%
}%
\SNIP{Hybrids-Paper-Statements:thm:pgf-n2pr-adr-derives-1}{%
\isa{\isaconst{n{\isadigit{2}}pr}\ {\isacharparenleft}{\kern0pt}{\isasymlambda}\isabound{x}\ \isabound{y}{\isachardot}{\kern0pt}\ {\isasymlbrace}\isaconst{try{\isacharunderscore}{\kern0pt}rule}\ \isaconst{adr{\isacharunderscore}{\kern0pt}derives}\ \isabound{x}\ \isabound{y}{\isasymrbrace}{\isacharparenright}{\kern0pt}}%
}%
\SNIP{Hybrids-Paper-Statements:thm:pgf-n2pr-adi-derives-0}{%
\isakeywordONE{thm}\isamarkupfalse%
\ pgf{\isacharunderscore}{\kern0pt}n{\isadigit{2}}pr{\isacharunderscore}{\kern0pt}adi{\isacharunderscore}{\kern0pt}derives%
\isanewline%
}%
\SNIP{Hybrids-Paper-Statements:thm:pgf-n2pr-adi-derives-1}{%
\isa{\isaconst{n{\isadigit{2}}pr}\ {\isacharparenleft}{\kern0pt}{\isasymlambda}\isabound{x}\ \isabound{y}{\isachardot}{\kern0pt}\ {\isasymlbrace}\isaconst{try{\isacharunderscore}{\kern0pt}rule}\ \isaconst{adi{\isacharunderscore}{\kern0pt}derives}\ \isabound{x}\ \isabound{y}{\isasymrbrace}{\isacharparenright}{\kern0pt}}%
}%
\SNIP{Hybrids-Paper-Statements:thm:pgf-adr-entails-re-0}{%
\isakeywordONE{thm}\isamarkupfalse%
\ pgf{\isacharunderscore}{\kern0pt}adr{\isacharunderscore}{\kern0pt}entails{\isacharunderscore}{\kern0pt}re%
\isanewline%
}%
\SNIP{Hybrids-Paper-Statements:thm:pgf-adr-entails-re-1}{%
\isa{\isaconst{renp}\ {\isacharparenleft}{\kern0pt}{\isasymlambda}\isabound{z}{\isachardot}{\kern0pt}\ \isaconst{prf{\isacharunderscore}{\kern0pt}derives{\isachardot}{\kern0pt}entails}\ \isaconst{adr{\isacharunderscore}{\kern0pt}derives}\ {\isacharparenleft}{\kern0pt}\isaconst{decode}\ {\isacharparenleft}{\kern0pt}\isaconst{cpx}\ \isabound{z}{\isacharparenright}{\kern0pt}{\isacharparenright}{\kern0pt}\ {\isacharparenleft}{\kern0pt}\isaconst{decode}\ {\isacharparenleft}{\kern0pt}\isaconst{cpy}\ \isabound{z}{\isacharparenright}{\kern0pt}{\isacharparenright}{\kern0pt}{\isacharparenright}{\kern0pt}}%
}%
\SNIP{Hybrids-Paper-Statements:thm:pgf-adi-entails-re-0}{%
\isakeywordONE{thm}\isamarkupfalse%
\ pgf{\isacharunderscore}{\kern0pt}adi{\isacharunderscore}{\kern0pt}entails{\isacharunderscore}{\kern0pt}re%
\isanewline%
}%
\SNIP{Hybrids-Paper-Statements:thm:pgf-adi-entails-re-1}{%
\isa{\isaconst{renp}\ {\isacharparenleft}{\kern0pt}{\isasymlambda}\isabound{z}{\isachardot}{\kern0pt}\ \isaconst{prf{\isacharunderscore}{\kern0pt}derives{\isachardot}{\kern0pt}entails}\ \isaconst{adi{\isacharunderscore}{\kern0pt}derives}\ {\isacharparenleft}{\kern0pt}\isaconst{decode}\ {\isacharparenleft}{\kern0pt}\isaconst{cpx}\ \isabound{z}{\isacharparenright}{\kern0pt}{\isacharparenright}{\kern0pt}\ {\isacharparenleft}{\kern0pt}\isaconst{decode}\ {\isacharparenleft}{\kern0pt}\isaconst{cpy}\ \isabound{z}{\isacharparenright}{\kern0pt}{\isacharparenright}{\kern0pt}{\isacharparenright}{\kern0pt}}%
}%
\SNIP{Hybrids-Paper-Statements:thm:pgf-adr-thms-re-0}{%
\isakeywordONE{thm}\isamarkupfalse%
\ pgf{\isacharunderscore}{\kern0pt}adr{\isacharunderscore}{\kern0pt}thms{\isacharunderscore}{\kern0pt}re%
\isanewline%
}%
\SNIP{Hybrids-Paper-Statements:thm:pgf-adr-thms-re-1}{%
\isa{\isaconst{renp}\ {\isacharparenleft}{\kern0pt}{\isasymlambda}\isabound{k}{\isachardot}{\kern0pt}\ \isaconst{prf{\isacharunderscore}{\kern0pt}derives{\isachardot}{\kern0pt}entails}\ \isaconst{adr{\isacharunderscore}{\kern0pt}derives}\ {\isasymemptyset}\ {\isacharparenleft}{\kern0pt}\isaconst{decode}\ \isabound{k}{\isacharparenright}{\kern0pt}{\isacharparenright}{\kern0pt}}%
}%
\SNIP{Hybrids-Paper-Statements:thm:pgf-adi-thms-re-0}{%
\isakeywordONE{thm}\isamarkupfalse%
\ pgf{\isacharunderscore}{\kern0pt}adi{\isacharunderscore}{\kern0pt}thms{\isacharunderscore}{\kern0pt}re%
\isanewline%
}%
\SNIP{Hybrids-Paper-Statements:thm:pgf-adi-thms-re-1}{%
\isa{\isaconst{renp}\ {\isacharparenleft}{\kern0pt}{\isasymlambda}\isabound{k}{\isachardot}{\kern0pt}\ \isaconst{prf{\isacharunderscore}{\kern0pt}derives{\isachardot}{\kern0pt}entails}\ \isaconst{adi{\isacharunderscore}{\kern0pt}derives}\ {\isasymemptyset}\ {\isacharparenleft}{\kern0pt}\isaconst{decode}\ \isabound{k}{\isacharparenright}{\kern0pt}{\isacharparenright}{\kern0pt}}%
}%
\SNIP{Hybrids-Paper-Statements:thm:pgf-adr-pg0-parts-0}{%
\isakeywordONE{thm}\isamarkupfalse%
\ pgf{\isacharunderscore}{\kern0pt}adr{\isacharunderscore}{\kern0pt}pg{\isadigit{0}}{\isacharunderscore}{\kern0pt}parts%
\isanewline%
}%
\SNIP{Hybrids-Paper-Statements:thm:pgf-adr-pg0-parts-1}{%
\isa{\isaconst{gsem}\ \isaconst{adr{\isacharunderscore}{\kern0pt}derives}\ {\isasymand}\ \isaconst{n{\isadigit{2}}pr}\ {\isacharparenleft}{\kern0pt}{\isasymlambda}\isabound{x}\ \isabound{y}{\isachardot}{\kern0pt}\ {\isasymlbrace}\isaconst{try{\isacharunderscore}{\kern0pt}rule}\ \isaconst{adr{\isacharunderscore}{\kern0pt}derives}\ \isabound{x}\ \isabound{y}{\isasymrbrace}{\isacharparenright}{\kern0pt}\ {\isasymand}\ {\isacharparenleft}{\kern0pt}{\isasymforall}\isabound{c}{\isachardot}{\kern0pt}\ \isaconst{wft}\ \isabound{c}\ {\isasymlongrightarrow}\ \isaconst{prf{\isacharunderscore}{\kern0pt}derives{\isachardot}{\kern0pt}entails}\ \isaconst{adr{\isacharunderscore}{\kern0pt}derives}\ {\isasymemptyset}\ \isabound{c}\ {\isacharequal}{\kern0pt}\ {\isacharparenleft}{\kern0pt}{\isasymexists}\isabound{s}{\isachardot}{\kern0pt}\ \isaconst{gsem{\isachardot}{\kern0pt}gwosr}\ \isaconst{adr{\isacharunderscore}{\kern0pt}derives}\ \isabound{s}\ \isabound{c}\ {\isasymlbrace}\isaconst{True}{\isasymrbrace}{\isacharparenright}{\kern0pt}{\isacharparenright}{\kern0pt}}%
}%
\SNIP{Hybrids-Paper-Statements:thm:pgf-adi-pg0-parts-0}{%
\isakeywordONE{thm}\isamarkupfalse%
\ pgf{\isacharunderscore}{\kern0pt}adi{\isacharunderscore}{\kern0pt}pg{\isadigit{0}}{\isacharunderscore}{\kern0pt}parts%
\isanewline%
}%
\SNIP{Hybrids-Paper-Statements:thm:pgf-adi-pg0-parts-1}{%
\isa{\isaconst{gsem}\ \isaconst{adi{\isacharunderscore}{\kern0pt}derives}\ {\isasymand}\ \isaconst{n{\isadigit{2}}pr}\ {\isacharparenleft}{\kern0pt}{\isasymlambda}\isabound{x}\ \isabound{y}{\isachardot}{\kern0pt}\ {\isasymlbrace}\isaconst{try{\isacharunderscore}{\kern0pt}rule}\ \isaconst{adi{\isacharunderscore}{\kern0pt}derives}\ \isabound{x}\ \isabound{y}{\isasymrbrace}{\isacharparenright}{\kern0pt}\ {\isasymand}\ {\isacharparenleft}{\kern0pt}{\isasymforall}\isabound{c}{\isachardot}{\kern0pt}\ \isaconst{wft}\ \isabound{c}\ {\isasymlongrightarrow}\ \isaconst{prf{\isacharunderscore}{\kern0pt}derives{\isachardot}{\kern0pt}entails}\ \isaconst{adi{\isacharunderscore}{\kern0pt}derives}\ {\isasymemptyset}\ \isabound{c}\ {\isacharequal}{\kern0pt}\ {\isacharparenleft}{\kern0pt}{\isasymexists}\isabound{s}{\isachardot}{\kern0pt}\ \isaconst{gsem{\isachardot}{\kern0pt}gwosr}\ \isaconst{adi{\isacharunderscore}{\kern0pt}derives}\ \isabound{s}\ \isabound{c}\ {\isasymlbrace}\isaconst{True}{\isasymrbrace}{\isacharparenright}{\kern0pt}{\isacharparenright}{\kern0pt}}%
}%
\SNIP{Hybrids-Paper-Statements:thm:pgf-adr-pg-re-0}{%
\isakeywordONE{thm}\isamarkupfalse%
\ pgf{\isacharunderscore}{\kern0pt}adr{\isacharunderscore}{\kern0pt}pg{\isacharunderscore}{\kern0pt}re%
\isanewline%
}%
\SNIP{Hybrids-Paper-Statements:thm:pgf-adr-pg-re-1}{%
\isa{\isaconst{renp}\ {\isacharparenleft}{\kern0pt}{\isasymlambda}\isabound{z}{\isachardot}{\kern0pt}\ \isaconst{prf{\isacharunderscore}{\kern0pt}derives{\isachardot}{\kern0pt}entails}\ \isaconst{adr{\isacharunderscore}{\kern0pt}derives}\ {\isacharparenleft}{\kern0pt}\isaconst{decode}\ {\isacharparenleft}{\kern0pt}\isaconst{cpx}\ \isabound{z}{\isacharparenright}{\kern0pt}{\isacharparenright}{\kern0pt}\ {\isacharparenleft}{\kern0pt}\isaconst{decode}\ {\isacharparenleft}{\kern0pt}\isaconst{cpy}\ \isabound{z}{\isacharparenright}{\kern0pt}{\isacharparenright}{\kern0pt}{\isacharparenright}{\kern0pt}\ {\isasymand}\ {\isacharparenleft}{\kern0pt}{\isasymforall}\isabound{c}{\isachardot}{\kern0pt}\ \isaconst{wft}\ \isabound{c}\ {\isasymlongrightarrow}\ \isaconst{prf{\isacharunderscore}{\kern0pt}derives{\isachardot}{\kern0pt}entails}\ \isaconst{adr{\isacharunderscore}{\kern0pt}derives}\ {\isasymemptyset}\ \isabound{c}\ {\isacharequal}{\kern0pt}\ {\isacharparenleft}{\kern0pt}{\isasymexists}\isabound{s}{\isachardot}{\kern0pt}\ \isaconst{gsem{\isachardot}{\kern0pt}gwosr}\ \isaconst{adr{\isacharunderscore}{\kern0pt}derives}\ \isabound{s}\ \isabound{c}\ {\isasymlbrace}\isaconst{True}{\isasymrbrace}{\isacharparenright}{\kern0pt}{\isacharparenright}{\kern0pt}}%
}%
\SNIP{Hybrids-Paper-Statements:thm:pgf-adi-pg-re-0}{%
\isakeywordONE{thm}\isamarkupfalse%
\ pgf{\isacharunderscore}{\kern0pt}adi{\isacharunderscore}{\kern0pt}pg{\isacharunderscore}{\kern0pt}re%
\isanewline%
}%
\SNIP{Hybrids-Paper-Statements:thm:pgf-adi-pg-re-1}{%
\isa{\isaconst{renp}\ {\isacharparenleft}{\kern0pt}{\isasymlambda}\isabound{z}{\isachardot}{\kern0pt}\ \isaconst{prf{\isacharunderscore}{\kern0pt}derives{\isachardot}{\kern0pt}entails}\ \isaconst{adi{\isacharunderscore}{\kern0pt}derives}\ {\isacharparenleft}{\kern0pt}\isaconst{decode}\ {\isacharparenleft}{\kern0pt}\isaconst{cpx}\ \isabound{z}{\isacharparenright}{\kern0pt}{\isacharparenright}{\kern0pt}\ {\isacharparenleft}{\kern0pt}\isaconst{decode}\ {\isacharparenleft}{\kern0pt}\isaconst{cpy}\ \isabound{z}{\isacharparenright}{\kern0pt}{\isacharparenright}{\kern0pt}{\isacharparenright}{\kern0pt}\ {\isasymand}\ {\isacharparenleft}{\kern0pt}{\isasymforall}\isabound{c}{\isachardot}{\kern0pt}\ \isaconst{wft}\ \isabound{c}\ {\isasymlongrightarrow}\ \isaconst{prf{\isacharunderscore}{\kern0pt}derives{\isachardot}{\kern0pt}entails}\ \isaconst{adi{\isacharunderscore}{\kern0pt}derives}\ {\isasymemptyset}\ \isabound{c}\ {\isacharequal}{\kern0pt}\ {\isacharparenleft}{\kern0pt}{\isasymexists}\isabound{s}{\isachardot}{\kern0pt}\ \isaconst{gsem{\isachardot}{\kern0pt}gwosr}\ \isaconst{adi{\isacharunderscore}{\kern0pt}derives}\ \isabound{s}\ \isabound{c}\ {\isasymlbrace}\isaconst{True}{\isasymrbrace}{\isacharparenright}{\kern0pt}{\isacharparenright}{\kern0pt}}%
}%
\SNIP{Hybrids-Paper-Statements:thm:pgf-adr-pg-ConRGA-0}{%
\isakeywordONE{thm}\isamarkupfalse%
\ pgf{\isacharunderscore}{\kern0pt}adr{\isacharunderscore}{\kern0pt}pg{\isacharunderscore}{\kern0pt}ConRGA%
\isanewline%
}%
\SNIP{Hybrids-Paper-Statements:thm:pgf-adr-pg-ConRGA-1}{%
\isa{{\isacharparenleft}{\kern0pt}\isaconst{gsem}\ \isaconst{adr{\isacharunderscore}{\kern0pt}derives}\ {\isasymand}\ \isaconst{n{\isadigit{2}}pr}\ {\isacharparenleft}{\kern0pt}{\isasymlambda}\isabound{x}\ \isabound{y}{\isachardot}{\kern0pt}\ {\isasymlbrace}\isaconst{try{\isacharunderscore}{\kern0pt}rule}\ \isaconst{adr{\isacharunderscore}{\kern0pt}derives}\ \isabound{x}\ \isabound{y}{\isasymrbrace}{\isacharparenright}{\kern0pt}\ {\isasymand}\ {\isacharparenleft}{\kern0pt}{\isasymforall}\isabound{c}{\isachardot}{\kern0pt}\ \isaconst{wft}\ \isabound{c}\ {\isasymlongrightarrow}\ \isaconst{prf{\isacharunderscore}{\kern0pt}derives{\isachardot}{\kern0pt}entails}\ \isaconst{adr{\isacharunderscore}{\kern0pt}derives}\ {\isasymemptyset}\ \isabound{c}\ {\isacharequal}{\kern0pt}\ {\isacharparenleft}{\kern0pt}{\isasymexists}\isabound{s}{\isachardot}{\kern0pt}\ \isaconst{gsem{\isachardot}{\kern0pt}gwosr}\ \isaconst{adr{\isacharunderscore}{\kern0pt}derives}\ \isabound{s}\ \isabound{c}\ {\isasymlbrace}\isaconst{True}{\isasymrbrace}{\isacharparenright}{\kern0pt}{\isacharparenright}{\kern0pt}{\isacharparenright}{\kern0pt}\ {\isasymand}\ \isaconst{prf{\isacharunderscore}{\kern0pt}derives{\isachardot}{\kern0pt}entails}\ \isaconst{adr{\isacharunderscore}{\kern0pt}derives}\ {\isasymemptyset}\ \isaconst{ConRGA}}%
}%
\SNIP{Hybrids-Paper-Statements:thm:pgf-adi-pg-ConIGA-0}{%
\isakeywordONE{thm}\isamarkupfalse%
\ pgf{\isacharunderscore}{\kern0pt}adi{\isacharunderscore}{\kern0pt}pg{\isacharunderscore}{\kern0pt}ConIGA%
\isanewline%
}%
\SNIP{Hybrids-Paper-Statements:thm:pgf-adi-pg-ConIGA-1}{%
\isa{{\isacharparenleft}{\kern0pt}\isaconst{gsem}\ \isaconst{adi{\isacharunderscore}{\kern0pt}derives}\ {\isasymand}\ \isaconst{n{\isadigit{2}}pr}\ {\isacharparenleft}{\kern0pt}{\isasymlambda}\isabound{x}\ \isabound{y}{\isachardot}{\kern0pt}\ {\isasymlbrace}\isaconst{try{\isacharunderscore}{\kern0pt}rule}\ \isaconst{adi{\isacharunderscore}{\kern0pt}derives}\ \isabound{x}\ \isabound{y}{\isasymrbrace}{\isacharparenright}{\kern0pt}\ {\isasymand}\ {\isacharparenleft}{\kern0pt}{\isasymforall}\isabound{c}{\isachardot}{\kern0pt}\ \isaconst{wft}\ \isabound{c}\ {\isasymlongrightarrow}\ \isaconst{prf{\isacharunderscore}{\kern0pt}derives{\isachardot}{\kern0pt}entails}\ \isaconst{adi{\isacharunderscore}{\kern0pt}derives}\ {\isasymemptyset}\ \isabound{c}\ {\isacharequal}{\kern0pt}\ {\isacharparenleft}{\kern0pt}{\isasymexists}\isabound{s}{\isachardot}{\kern0pt}\ \isaconst{gsem{\isachardot}{\kern0pt}gwosr}\ \isaconst{adi{\isacharunderscore}{\kern0pt}derives}\ \isabound{s}\ \isabound{c}\ {\isasymlbrace}\isaconst{True}{\isasymrbrace}{\isacharparenright}{\kern0pt}{\isacharparenright}{\kern0pt}{\isacharparenright}{\kern0pt}\ {\isasymand}\ \isaconst{prf{\isacharunderscore}{\kern0pt}derives{\isachardot}{\kern0pt}entails}\ \isaconst{adi{\isacharunderscore}{\kern0pt}derives}\ {\isasymemptyset}\ \isaconst{ConIGA}}%
}%
\SNIP{Hybrids-Paper-Statements:thm:pgf-adr-halting-undecided-0}{%
\isakeywordONE{thm}\isamarkupfalse%
\ pgf{\isacharunderscore}{\kern0pt}adr{\isacharunderscore}{\kern0pt}halting{\isacharunderscore}{\kern0pt}undecided%
\isanewline%
}%
\SNIP{Hybrids-Paper-Statements:thm:pgf-adr-halting-undecided-1}{%
\isa{{\isasymexists}\isabound{x}{\isachardot}{\kern0pt}\ \isabound{x}\ {\isasymin}\ {\isacharminus}{\kern0pt}\ \isaconst{diagK}\ {\isasymand}\ {\isasymnot}\ \isaconst{prf{\isacharunderscore}{\kern0pt}derives{\isachardot}{\kern0pt}entails}\ \isaconst{adr{\isacharunderscore}{\kern0pt}derives}\ {\isasymemptyset}\ {\isacharparenleft}{\kern0pt}\isactrlbold A\ \isactrlbold {\isasymcdot}\ \isaconst{ofam}\ \isabound{x}\ \isactrlbold B{\isacharparenright}{\kern0pt}}%
}%
\SNIP{Hybrids-Paper-Statements:thm:pgf-adi-halting-undecided-0}{%
\isakeywordONE{thm}\isamarkupfalse%
\ pgf{\isacharunderscore}{\kern0pt}adi{\isacharunderscore}{\kern0pt}halting{\isacharunderscore}{\kern0pt}undecided%
\isanewline%
}%
\SNIP{Hybrids-Paper-Statements:thm:pgf-adi-halting-undecided-1}{%
\isa{{\isasymexists}\isabound{x}{\isachardot}{\kern0pt}\ \isabound{x}\ {\isasymin}\ {\isacharminus}{\kern0pt}\ \isaconst{diagK}\ {\isasymand}\ {\isasymnot}\ \isaconst{prf{\isacharunderscore}{\kern0pt}derives{\isachardot}{\kern0pt}entails}\ \isaconst{adi{\isacharunderscore}{\kern0pt}derives}\ {\isasymemptyset}\ {\isacharparenleft}{\kern0pt}\isactrlbold A\ \isactrlbold {\isasymcdot}\ \isaconst{ofam}\ \isabound{x}\ \isactrlbold B{\isacharparenright}{\kern0pt}}%
}%
\SNIP{Hybrids-Paper-Statements:thm:pgf-entails-re-of-n2pr-0}{%
\isakeywordONE{thm}\isamarkupfalse%
\ pgf{\isacharunderscore}{\kern0pt}entails{\isacharunderscore}{\kern0pt}re{\isacharunderscore}{\kern0pt}of{\isacharunderscore}{\kern0pt}n{\isadigit{2}}pr%
\isanewline%
}%
\SNIP{Hybrids-Paper-Statements:thm:pgf-entails-re-of-n2pr-1}{%
\isa{\isaconst{n{\isadigit{2}}pr}\ {\isacharparenleft}{\kern0pt}{\isasymlambda}\isabound{x}\ \isabound{y}{\isachardot}{\kern0pt}\ {\isasymlbrace}\isaconst{try{\isacharunderscore}{\kern0pt}rule}\ \isavar{S}\ \isabound{x}\ \isabound{y}{\isasymrbrace}{\isacharparenright}{\kern0pt}\ {\isasymLongrightarrow}\ \isaconst{renp}\ {\isacharparenleft}{\kern0pt}{\isasymlambda}\isabound{z}{\isachardot}{\kern0pt}\ \isaconst{prf{\isacharunderscore}{\kern0pt}derives{\isachardot}{\kern0pt}entails}\ \isavar{S}\ {\isacharparenleft}{\kern0pt}\isaconst{decode}\ {\isacharparenleft}{\kern0pt}\isaconst{cpx}\ \isabound{z}{\isacharparenright}{\kern0pt}{\isacharparenright}{\kern0pt}\ {\isacharparenleft}{\kern0pt}\isaconst{decode}\ {\isacharparenleft}{\kern0pt}\isaconst{cpy}\ \isabound{z}{\isacharparenright}{\kern0pt}{\isacharparenright}{\kern0pt}{\isacharparenright}{\kern0pt}}%
}%
\SNIP{Hybrids-Paper-Statements:thm:pgf-thms-re-of-n2pr-0}{%
\isakeywordONE{thm}\isamarkupfalse%
\ pgf{\isacharunderscore}{\kern0pt}thms{\isacharunderscore}{\kern0pt}re{\isacharunderscore}{\kern0pt}of{\isacharunderscore}{\kern0pt}n{\isadigit{2}}pr%
\isanewline%
}%
\SNIP{Hybrids-Paper-Statements:thm:pgf-thms-re-of-n2pr-1}{%
\isa{\isaconst{n{\isadigit{2}}pr}\ {\isacharparenleft}{\kern0pt}{\isasymlambda}\isabound{x}\ \isabound{y}{\isachardot}{\kern0pt}\ {\isasymlbrace}\isaconst{try{\isacharunderscore}{\kern0pt}rule}\ \isavar{S}\ \isabound{x}\ \isabound{y}{\isasymrbrace}{\isacharparenright}{\kern0pt}\ {\isasymLongrightarrow}\ \isaconst{renp}\ {\isacharparenleft}{\kern0pt}{\isasymlambda}\isabound{k}{\isachardot}{\kern0pt}\ \isaconst{prf{\isacharunderscore}{\kern0pt}derives{\isachardot}{\kern0pt}entails}\ \isavar{S}\ {\isasymemptyset}\ {\isacharparenleft}{\kern0pt}\isaconst{decode}\ \isabound{k}{\isacharparenright}{\kern0pt}{\isacharparenright}{\kern0pt}}%
}%
\SNIP{Hybrids-Paper-Statements:setup:b2aebec58a5d2bb3-0-0}{%
hps{\isacharunderscore}{\kern0pt}prefer\ {\isacharbrackleft}{\kern0pt}{\isachardoublequote}{\kern0pt}gma{\isacharunderscore}{\kern0pt}ex{\isacharunderscore}{\kern0pt}A{\isadigit{0}}{\isachardoublequote}{\kern0pt}{\isacharcomma}{\kern0pt}\ {\isachardoublequote}{\kern0pt}gpg{\isacharunderscore}{\kern0pt}ctl{\isacharunderscore}{\kern0pt}idf{\isachardoublequote}{\kern0pt}{\isacharcomma}{\kern0pt}\ {\isachardoublequote}{\kern0pt}gmd{\isacharunderscore}{\kern0pt}NN{\isachardoublequote}{\kern0pt}{\isacharbrackright}{\kern0pt}%
}%
\SNIP{Hybrids-Paper-Statements:setup:b2aebec58a5d2bb3-0}{%
\isakeywordONE{setup}\isamarkupfalse%
\ {\Cartouche{Hybrids-Paper-Statements:setup:b2aebec58a5d2bb3}{0}{0}}%
\endisatagML
{\isafoldML}%
\isadelimML
\endisadelimML%
}%
\SNIP{Hybrids-Paper-Statements:context:rga+11-0}{%
\isakeywordONE{context}\isamarkupfalse%
\ rga%
}%
\SNIP{Hybrids-Paper-Statements:thm:gmd-num-code-0}{%
\isakeywordONE{thm}\isamarkupfalse%
\ gmd{\isacharunderscore}{\kern0pt}num{\isacharunderscore}{\kern0pt}code%
\isanewline%
}%
\SNIP{Hybrids-Paper-Statements:thm:gmd-num-code-1}{%
\isa{{\isasymemptyset}\ {\isasymturnstile}\ \isaconst{cmVal}\ {\isacharparenleft}{\kern0pt}\isaconst{gmkC}\ {\isacharparenleft}{\kern0pt}\isaconst{gms{\isacharunderscore}{\kern0pt}erO}\ {\isacharparenleft}{\kern0pt}\isaconst{gmd{\isacharunderscore}{\kern0pt}num}\ \isavar{k}{\isacharparenright}{\kern0pt}{\isacharparenright}{\kern0pt}\ {\isacharbrackleft}{\kern0pt}{\isacharbrackright}{\kern0pt}{\isacharparenright}{\kern0pt}\ {\isacharparenleft}{\kern0pt}\isactrlbold n\isavar{k}{\isacharparenright}{\kern0pt}}%
}%
\SNIP{Hybrids-Paper-Statements:thm:gmd-codeval-eq-any-0}{%
\isakeywordONE{thm}\isamarkupfalse%
\ gmd{\isacharunderscore}{\kern0pt}codeval{\isacharunderscore}{\kern0pt}eq{\isacharunderscore}{\kern0pt}any%
\isanewline%
}%
\SNIP{Hybrids-Paper-Statements:thm:gmd-codeval-eq-any-1}{%
\isa{\isaconst{gml{\isacharunderscore}{\kern0pt}der}\ {\isacharparenleft}{\kern0pt}\isaconst{JElEq}\ {\isacharbrackleft}{\kern0pt}{\isacharbrackright}{\kern0pt}\ \isavar{a}\ {\isacharparenleft}{\kern0pt}\isaconst{gmd{\isacharunderscore}{\kern0pt}num}\ \isavar{n}{\isacharparenright}{\kern0pt}\ \isaconst{gmlNat}{\isacharparenright}{\kern0pt}\ {\isasymLongrightarrow}\ {\isasymemptyset}\ {\isasymturnstile}\ \isaconst{cmVal}\ {\isacharparenleft}{\kern0pt}\isaconst{gmkC}\ {\isacharparenleft}{\kern0pt}\isaconst{gms{\isacharunderscore}{\kern0pt}erO}\ \isavar{a}{\isacharparenright}{\kern0pt}\ {\isacharbrackleft}{\kern0pt}{\isacharbrackright}{\kern0pt}{\isacharparenright}{\kern0pt}\ {\isacharparenleft}{\kern0pt}\isactrlbold n\isavar{n}{\isacharparenright}{\kern0pt}}%
}%
\SNIP{Hybrids-Paper-Statements:thm:gmk-ex-neg-guard-0}{%
\isakeywordONE{thm}\isamarkupfalse%
\ gmk{\isacharunderscore}{\kern0pt}ex{\isacharunderscore}{\kern0pt}neg{\isacharunderscore}{\kern0pt}guard%
\isanewline%
}%
\SNIP{Hybrids-Paper-Statements:thm:gmk-ex-neg-guard-1}{%
\isa{{\isasymnot}\ \isaconst{gml{\isacharunderscore}{\kern0pt}pos}\ \isaconst{gmd{\isacharunderscore}{\kern0pt}NN}}%
}%
\SNIP{Hybrids-Paper-Statements:context:gzf-evalA+2-0}{%
\isakeywordONE{context}\isamarkupfalse%
\ gzf{\isacharunderscore}{\kern0pt}evalA%
}%
\SNIP{Hybrids-Paper-Statements:thm:gml-uZ-psat-total-0}{%
\isakeywordONE{thm}\isamarkupfalse%
\ gml{\isacharunderscore}{\kern0pt}uZ{\isacharunderscore}{\kern0pt}psat{\isacharunderscore}{\kern0pt}total%
\isanewline%
}%
\SNIP{Hybrids-Paper-Statements:thm:gml-uZ-psat-total-1}{%
\isa{{\isasymexists}{\isacharbang}{\kern0pt}\isabound{b}{\isachardot}{\kern0pt}\ \isaconst{gml{\isacharunderscore}{\kern0pt}psat}\ \isavar{{\isasymeta}}\ \isaconst{gml{\isacharunderscore}{\kern0pt}uZ}\ \isabound{b}\isasep\isanewline%
}%
\SNIP{Hybrids-Paper-Statements:thm:gml-uZ-psat-total-2}{%
{\isasymexists}{\isacharbang}{\kern0pt}\isabound{b}{\isachardot}{\kern0pt}\ \isaconst{gml{\isacharunderscore}{\kern0pt}psat}\ \isavar{{\isasymeta}}\ \isaconst{gml{\isacharunderscore}{\kern0pt}uZF}\ \isabound{b}}%
}%
\SNIP{Hybrids-Paper-Statements:setup:d240e7ab69198e4e+1-0-0}{%
hps{\isacharunderscore}{\kern0pt}prefer\ {\isacharbrackleft}{\kern0pt}{\isachardoublequote}{\kern0pt}gma{\isacharunderscore}{\kern0pt}ex{\isacharunderscore}{\kern0pt}A{\isadigit{0}}{\isachardoublequote}{\kern0pt}{\isacharcomma}{\kern0pt}\ {\isachardoublequote}{\kern0pt}gpg{\isacharunderscore}{\kern0pt}ctl{\isacharunderscore}{\kern0pt}idf{\isachardoublequote}{\kern0pt}{\isacharcomma}{\kern0pt}\ {\isachardoublequote}{\kern0pt}gpg{\isacharunderscore}{\kern0pt}ctl{\isacharunderscore}{\kern0pt}PiNN{\isachardoublequote}{\kern0pt}{\isacharbrackright}{\kern0pt}%
}%
\SNIP{Hybrids-Paper-Statements:setup:d240e7ab69198e4e+1-0}{%
\isakeywordONE{setup}\isamarkupfalse%
\ {\Cartouche{Hybrids-Paper-Statements:setup:d240e7ab69198e4e+1}{0}{0}}%
\endisatagML
{\isafoldML}%
\isadelimML
\endisadelimML%
}%
\SNIP{Hybrids-Paper-Statements:context:rga+12-0}{%
\isakeywordONE{context}\isamarkupfalse%
\ rga%
}%
\SNIP{Hybrids-Paper-Statements:thm:pgf-adr-open-iff+1-0}{%
\isakeywordONE{thm}\isamarkupfalse%
\ pgf{\isacharunderscore}{\kern0pt}adr{\isacharunderscore}{\kern0pt}open{\isacharunderscore}{\kern0pt}iff%
\isanewline%
}%
\SNIP{Hybrids-Paper-Statements:thm:pgf-adr-open-iff+1-1}{%
\isa{\isaconst{wft}\ \isavar{c}\ {\isasymLongrightarrow}\ \isaconst{prf{\isacharunderscore}{\kern0pt}derives{\isachardot}{\kern0pt}entails}\ \isaconst{adr{\isacharunderscore}{\kern0pt}derives}\ {\isasymemptyset}\ \isavar{c}\ {\isacharequal}{\kern0pt}\ {\isacharparenleft}{\kern0pt}{\isasymexists}\isabound{s}{\isachardot}{\kern0pt}\ \isaconst{gsem{\isachardot}{\kern0pt}gwosr}\ \isaconst{adr{\isacharunderscore}{\kern0pt}derives}\ \isabound{s}\ \isavar{c}\ {\isasymlbrace}\isaconst{True}{\isasymrbrace}{\isacharparenright}{\kern0pt}}%
}%
\SNIP{Hybrids-Paper-Statements:thm:pgf-adi-open-iff+1-0}{%
\isakeywordONE{thm}\isamarkupfalse%
\ pgf{\isacharunderscore}{\kern0pt}adi{\isacharunderscore}{\kern0pt}open{\isacharunderscore}{\kern0pt}iff%
\isanewline%
}%
\SNIP{Hybrids-Paper-Statements:thm:pgf-adi-open-iff+1-1}{%
\isa{\isaconst{wft}\ \isavar{c}\ {\isasymLongrightarrow}\ \isaconst{prf{\isacharunderscore}{\kern0pt}derives{\isachardot}{\kern0pt}entails}\ \isaconst{adi{\isacharunderscore}{\kern0pt}derives}\ {\isasymemptyset}\ \isavar{c}\ {\isacharequal}{\kern0pt}\ {\isacharparenleft}{\kern0pt}{\isasymexists}\isabound{s}{\isachardot}{\kern0pt}\ \isaconst{gsem{\isachardot}{\kern0pt}gwosr}\ \isaconst{adi{\isacharunderscore}{\kern0pt}derives}\ \isabound{s}\ \isavar{c}\ {\isasymlbrace}\isaconst{True}{\isasymrbrace}{\isacharparenright}{\kern0pt}}%
}%
\SNIP{Hybrids-Paper-Statements:thm:pgf-isCmp-iff+1-0}{%
\isakeywordONE{thm}\isamarkupfalse%
\ pgf{\isacharunderscore}{\kern0pt}isCmp{\isacharunderscore}{\kern0pt}iff%
\isanewline%
}%
\SNIP{Hybrids-Paper-Statements:thm:pgf-isCmp-iff+1-1}{%
\isa{\isaconst{pgfIsCmp}\ \isavar{t}\ {\isacharequal}{\kern0pt}\ {\isacharparenleft}{\kern0pt}{\isasymexists}\isabound{F}{\isachardot}{\kern0pt}\ \isavar{t}\ {\isacharequal}{\kern0pt}\ \isaconst{cmp}\ \isabound{F}{\isacharparenright}{\kern0pt}}%
}%
\SNIP{Hybrids-Paper-Statements:thm:n2pr-pgfIsCmpI+1-0}{%
\isakeywordONE{thm}\isamarkupfalse%
\ n{\isadigit{2}}pr{\isacharunderscore}{\kern0pt}pgfIsCmpI%
\isanewline%
}%
\SNIP{Hybrids-Paper-Statements:thm:n2pr-pgfIsCmpI+1-1}{%
\isa{\isaconst{n{\isadigit{2}}pr}\ {\isacharparenleft}{\kern0pt}{\isasymlambda}\isabound{x}\ \isabound{y}{\isachardot}{\kern0pt}\ {\isasymlbrace}\isavar{t}\ \isabound{x}\ \isabound{y}{\isasymrbrace}{\isacharparenright}{\kern0pt}\ {\isasymLongrightarrow}\ \isaconst{n{\isadigit{2}}pr}\ {\isacharparenleft}{\kern0pt}{\isasymlambda}\isabound{x}\ \isabound{y}{\isachardot}{\kern0pt}\ {\isasymlbrace}\isaconst{pgfIsCmp}\ {\isacharparenleft}{\kern0pt}\isavar{t}\ \isabound{x}\ \isabound{y}{\isacharparenright}{\kern0pt}{\isasymrbrace}{\isacharparenright}{\kern0pt}}%
}%
\SNIP{Hybrids-Paper-Statements:thm:pgf-n2pr-adr-derives+1-0}{%
\isakeywordONE{thm}\isamarkupfalse%
\ pgf{\isacharunderscore}{\kern0pt}n{\isadigit{2}}pr{\isacharunderscore}{\kern0pt}adr{\isacharunderscore}{\kern0pt}derives%
\isanewline%
}%
\SNIP{Hybrids-Paper-Statements:thm:pgf-n2pr-adr-derives+1-1}{%
\isa{\isaconst{n{\isadigit{2}}pr}\ {\isacharparenleft}{\kern0pt}{\isasymlambda}\isabound{x}\ \isabound{y}{\isachardot}{\kern0pt}\ {\isasymlbrace}\isaconst{try{\isacharunderscore}{\kern0pt}rule}\ \isaconst{adr{\isacharunderscore}{\kern0pt}derives}\ \isabound{x}\ \isabound{y}{\isasymrbrace}{\isacharparenright}{\kern0pt}}%
}%
\SNIP{Hybrids-Paper-Statements:thm:pgf-n2pr-adi-derives+1-0}{%
\isakeywordONE{thm}\isamarkupfalse%
\ pgf{\isacharunderscore}{\kern0pt}n{\isadigit{2}}pr{\isacharunderscore}{\kern0pt}adi{\isacharunderscore}{\kern0pt}derives%
\isanewline%
}%
\SNIP{Hybrids-Paper-Statements:thm:pgf-n2pr-adi-derives+1-1}{%
\isa{\isaconst{n{\isadigit{2}}pr}\ {\isacharparenleft}{\kern0pt}{\isasymlambda}\isabound{x}\ \isabound{y}{\isachardot}{\kern0pt}\ {\isasymlbrace}\isaconst{try{\isacharunderscore}{\kern0pt}rule}\ \isaconst{adi{\isacharunderscore}{\kern0pt}derives}\ \isabound{x}\ \isabound{y}{\isasymrbrace}{\isacharparenright}{\kern0pt}}%
}%
\SNIP{Hybrids-Paper-Statements:thm:pgf-adr-entails-re+1-0}{%
\isakeywordONE{thm}\isamarkupfalse%
\ pgf{\isacharunderscore}{\kern0pt}adr{\isacharunderscore}{\kern0pt}entails{\isacharunderscore}{\kern0pt}re%
\isanewline%
}%
\SNIP{Hybrids-Paper-Statements:thm:pgf-adr-entails-re+1-1}{%
\isa{\isaconst{renp}\ {\isacharparenleft}{\kern0pt}{\isasymlambda}\isabound{z}{\isachardot}{\kern0pt}\ \isaconst{prf{\isacharunderscore}{\kern0pt}derives{\isachardot}{\kern0pt}entails}\ \isaconst{adr{\isacharunderscore}{\kern0pt}derives}\ {\isacharparenleft}{\kern0pt}\isaconst{decode}\ {\isacharparenleft}{\kern0pt}\isaconst{cpx}\ \isabound{z}{\isacharparenright}{\kern0pt}{\isacharparenright}{\kern0pt}\ {\isacharparenleft}{\kern0pt}\isaconst{decode}\ {\isacharparenleft}{\kern0pt}\isaconst{cpy}\ \isabound{z}{\isacharparenright}{\kern0pt}{\isacharparenright}{\kern0pt}{\isacharparenright}{\kern0pt}}%
}%
\SNIP{Hybrids-Paper-Statements:thm:pgf-adi-entails-re+1-0}{%
\isakeywordONE{thm}\isamarkupfalse%
\ pgf{\isacharunderscore}{\kern0pt}adi{\isacharunderscore}{\kern0pt}entails{\isacharunderscore}{\kern0pt}re%
\isanewline%
}%
\SNIP{Hybrids-Paper-Statements:thm:pgf-adi-entails-re+1-1}{%
\isa{\isaconst{renp}\ {\isacharparenleft}{\kern0pt}{\isasymlambda}\isabound{z}{\isachardot}{\kern0pt}\ \isaconst{prf{\isacharunderscore}{\kern0pt}derives{\isachardot}{\kern0pt}entails}\ \isaconst{adi{\isacharunderscore}{\kern0pt}derives}\ {\isacharparenleft}{\kern0pt}\isaconst{decode}\ {\isacharparenleft}{\kern0pt}\isaconst{cpx}\ \isabound{z}{\isacharparenright}{\kern0pt}{\isacharparenright}{\kern0pt}\ {\isacharparenleft}{\kern0pt}\isaconst{decode}\ {\isacharparenleft}{\kern0pt}\isaconst{cpy}\ \isabound{z}{\isacharparenright}{\kern0pt}{\isacharparenright}{\kern0pt}{\isacharparenright}{\kern0pt}}%
}%
\SNIP{Hybrids-Paper-Statements:thm:pgf-adr-thms-re+1-0}{%
\isakeywordONE{thm}\isamarkupfalse%
\ pgf{\isacharunderscore}{\kern0pt}adr{\isacharunderscore}{\kern0pt}thms{\isacharunderscore}{\kern0pt}re%
\isanewline%
}%
\SNIP{Hybrids-Paper-Statements:thm:pgf-adr-thms-re+1-1}{%
\isa{\isaconst{renp}\ {\isacharparenleft}{\kern0pt}{\isasymlambda}\isabound{k}{\isachardot}{\kern0pt}\ \isaconst{prf{\isacharunderscore}{\kern0pt}derives{\isachardot}{\kern0pt}entails}\ \isaconst{adr{\isacharunderscore}{\kern0pt}derives}\ {\isasymemptyset}\ {\isacharparenleft}{\kern0pt}\isaconst{decode}\ \isabound{k}{\isacharparenright}{\kern0pt}{\isacharparenright}{\kern0pt}}%
}%
\SNIP{Hybrids-Paper-Statements:thm:pgf-adi-thms-re+1-0}{%
\isakeywordONE{thm}\isamarkupfalse%
\ pgf{\isacharunderscore}{\kern0pt}adi{\isacharunderscore}{\kern0pt}thms{\isacharunderscore}{\kern0pt}re%
\isanewline%
}%
\SNIP{Hybrids-Paper-Statements:thm:pgf-adi-thms-re+1-1}{%
\isa{\isaconst{renp}\ {\isacharparenleft}{\kern0pt}{\isasymlambda}\isabound{k}{\isachardot}{\kern0pt}\ \isaconst{prf{\isacharunderscore}{\kern0pt}derives{\isachardot}{\kern0pt}entails}\ \isaconst{adi{\isacharunderscore}{\kern0pt}derives}\ {\isasymemptyset}\ {\isacharparenleft}{\kern0pt}\isaconst{decode}\ \isabound{k}{\isacharparenright}{\kern0pt}{\isacharparenright}{\kern0pt}}%
}%
\SNIP{Hybrids-Paper-Statements:thm:pgf-adr-pg0-parts+1-0}{%
\isakeywordONE{thm}\isamarkupfalse%
\ pgf{\isacharunderscore}{\kern0pt}adr{\isacharunderscore}{\kern0pt}pg{\isadigit{0}}{\isacharunderscore}{\kern0pt}parts%
\isanewline%
}%
\SNIP{Hybrids-Paper-Statements:thm:pgf-adr-pg0-parts+1-1}{%
\isa{\isaconst{gsem}\ \isaconst{adr{\isacharunderscore}{\kern0pt}derives}\ {\isasymand}\ \isaconst{n{\isadigit{2}}pr}\ {\isacharparenleft}{\kern0pt}{\isasymlambda}\isabound{x}\ \isabound{y}{\isachardot}{\kern0pt}\ {\isasymlbrace}\isaconst{try{\isacharunderscore}{\kern0pt}rule}\ \isaconst{adr{\isacharunderscore}{\kern0pt}derives}\ \isabound{x}\ \isabound{y}{\isasymrbrace}{\isacharparenright}{\kern0pt}\ {\isasymand}\ {\isacharparenleft}{\kern0pt}{\isasymforall}\isabound{c}{\isachardot}{\kern0pt}\ \isaconst{wft}\ \isabound{c}\ {\isasymlongrightarrow}\ \isaconst{prf{\isacharunderscore}{\kern0pt}derives{\isachardot}{\kern0pt}entails}\ \isaconst{adr{\isacharunderscore}{\kern0pt}derives}\ {\isasymemptyset}\ \isabound{c}\ {\isacharequal}{\kern0pt}\ {\isacharparenleft}{\kern0pt}{\isasymexists}\isabound{s}{\isachardot}{\kern0pt}\ \isaconst{gsem{\isachardot}{\kern0pt}gwosr}\ \isaconst{adr{\isacharunderscore}{\kern0pt}derives}\ \isabound{s}\ \isabound{c}\ {\isasymlbrace}\isaconst{True}{\isasymrbrace}{\isacharparenright}{\kern0pt}{\isacharparenright}{\kern0pt}}%
}%
\SNIP{Hybrids-Paper-Statements:thm:pgf-adi-pg0-parts+1-0}{%
\isakeywordONE{thm}\isamarkupfalse%
\ pgf{\isacharunderscore}{\kern0pt}adi{\isacharunderscore}{\kern0pt}pg{\isadigit{0}}{\isacharunderscore}{\kern0pt}parts%
\isanewline%
}%
\SNIP{Hybrids-Paper-Statements:thm:pgf-adi-pg0-parts+1-1}{%
\isa{\isaconst{gsem}\ \isaconst{adi{\isacharunderscore}{\kern0pt}derives}\ {\isasymand}\ \isaconst{n{\isadigit{2}}pr}\ {\isacharparenleft}{\kern0pt}{\isasymlambda}\isabound{x}\ \isabound{y}{\isachardot}{\kern0pt}\ {\isasymlbrace}\isaconst{try{\isacharunderscore}{\kern0pt}rule}\ \isaconst{adi{\isacharunderscore}{\kern0pt}derives}\ \isabound{x}\ \isabound{y}{\isasymrbrace}{\isacharparenright}{\kern0pt}\ {\isasymand}\ {\isacharparenleft}{\kern0pt}{\isasymforall}\isabound{c}{\isachardot}{\kern0pt}\ \isaconst{wft}\ \isabound{c}\ {\isasymlongrightarrow}\ \isaconst{prf{\isacharunderscore}{\kern0pt}derives{\isachardot}{\kern0pt}entails}\ \isaconst{adi{\isacharunderscore}{\kern0pt}derives}\ {\isasymemptyset}\ \isabound{c}\ {\isacharequal}{\kern0pt}\ {\isacharparenleft}{\kern0pt}{\isasymexists}\isabound{s}{\isachardot}{\kern0pt}\ \isaconst{gsem{\isachardot}{\kern0pt}gwosr}\ \isaconst{adi{\isacharunderscore}{\kern0pt}derives}\ \isabound{s}\ \isabound{c}\ {\isasymlbrace}\isaconst{True}{\isasymrbrace}{\isacharparenright}{\kern0pt}{\isacharparenright}{\kern0pt}}%
}%
\SNIP{Hybrids-Paper-Statements:thm:pgf-adr-pg-re+1-0}{%
\isakeywordONE{thm}\isamarkupfalse%
\ pgf{\isacharunderscore}{\kern0pt}adr{\isacharunderscore}{\kern0pt}pg{\isacharunderscore}{\kern0pt}re%
\isanewline%
}%
\SNIP{Hybrids-Paper-Statements:thm:pgf-adr-pg-re+1-1}{%
\isa{\isaconst{renp}\ {\isacharparenleft}{\kern0pt}{\isasymlambda}\isabound{z}{\isachardot}{\kern0pt}\ \isaconst{prf{\isacharunderscore}{\kern0pt}derives{\isachardot}{\kern0pt}entails}\ \isaconst{adr{\isacharunderscore}{\kern0pt}derives}\ {\isacharparenleft}{\kern0pt}\isaconst{decode}\ {\isacharparenleft}{\kern0pt}\isaconst{cpx}\ \isabound{z}{\isacharparenright}{\kern0pt}{\isacharparenright}{\kern0pt}\ {\isacharparenleft}{\kern0pt}\isaconst{decode}\ {\isacharparenleft}{\kern0pt}\isaconst{cpy}\ \isabound{z}{\isacharparenright}{\kern0pt}{\isacharparenright}{\kern0pt}{\isacharparenright}{\kern0pt}\ {\isasymand}\ {\isacharparenleft}{\kern0pt}{\isasymforall}\isabound{c}{\isachardot}{\kern0pt}\ \isaconst{wft}\ \isabound{c}\ {\isasymlongrightarrow}\ \isaconst{prf{\isacharunderscore}{\kern0pt}derives{\isachardot}{\kern0pt}entails}\ \isaconst{adr{\isacharunderscore}{\kern0pt}derives}\ {\isasymemptyset}\ \isabound{c}\ {\isacharequal}{\kern0pt}\ {\isacharparenleft}{\kern0pt}{\isasymexists}\isabound{s}{\isachardot}{\kern0pt}\ \isaconst{gsem{\isachardot}{\kern0pt}gwosr}\ \isaconst{adr{\isacharunderscore}{\kern0pt}derives}\ \isabound{s}\ \isabound{c}\ {\isasymlbrace}\isaconst{True}{\isasymrbrace}{\isacharparenright}{\kern0pt}{\isacharparenright}{\kern0pt}}%
}%
\SNIP{Hybrids-Paper-Statements:thm:pgf-adi-pg-re+1-0}{%
\isakeywordONE{thm}\isamarkupfalse%
\ pgf{\isacharunderscore}{\kern0pt}adi{\isacharunderscore}{\kern0pt}pg{\isacharunderscore}{\kern0pt}re%
\isanewline%
}%
\SNIP{Hybrids-Paper-Statements:thm:pgf-adi-pg-re+1-1}{%
\isa{\isaconst{renp}\ {\isacharparenleft}{\kern0pt}{\isasymlambda}\isabound{z}{\isachardot}{\kern0pt}\ \isaconst{prf{\isacharunderscore}{\kern0pt}derives{\isachardot}{\kern0pt}entails}\ \isaconst{adi{\isacharunderscore}{\kern0pt}derives}\ {\isacharparenleft}{\kern0pt}\isaconst{decode}\ {\isacharparenleft}{\kern0pt}\isaconst{cpx}\ \isabound{z}{\isacharparenright}{\kern0pt}{\isacharparenright}{\kern0pt}\ {\isacharparenleft}{\kern0pt}\isaconst{decode}\ {\isacharparenleft}{\kern0pt}\isaconst{cpy}\ \isabound{z}{\isacharparenright}{\kern0pt}{\isacharparenright}{\kern0pt}{\isacharparenright}{\kern0pt}\ {\isasymand}\ {\isacharparenleft}{\kern0pt}{\isasymforall}\isabound{c}{\isachardot}{\kern0pt}\ \isaconst{wft}\ \isabound{c}\ {\isasymlongrightarrow}\ \isaconst{prf{\isacharunderscore}{\kern0pt}derives{\isachardot}{\kern0pt}entails}\ \isaconst{adi{\isacharunderscore}{\kern0pt}derives}\ {\isasymemptyset}\ \isabound{c}\ {\isacharequal}{\kern0pt}\ {\isacharparenleft}{\kern0pt}{\isasymexists}\isabound{s}{\isachardot}{\kern0pt}\ \isaconst{gsem{\isachardot}{\kern0pt}gwosr}\ \isaconst{adi{\isacharunderscore}{\kern0pt}derives}\ \isabound{s}\ \isabound{c}\ {\isasymlbrace}\isaconst{True}{\isasymrbrace}{\isacharparenright}{\kern0pt}{\isacharparenright}{\kern0pt}}%
}%
\SNIP{Hybrids-Paper-Statements:thm:pgf-adr-pg-ConRGA+1-0}{%
\isakeywordONE{thm}\isamarkupfalse%
\ pgf{\isacharunderscore}{\kern0pt}adr{\isacharunderscore}{\kern0pt}pg{\isacharunderscore}{\kern0pt}ConRGA%
\isanewline%
}%
\SNIP{Hybrids-Paper-Statements:thm:pgf-adr-pg-ConRGA+1-1}{%
\isa{{\isacharparenleft}{\kern0pt}\isaconst{gsem}\ \isaconst{adr{\isacharunderscore}{\kern0pt}derives}\ {\isasymand}\ \isaconst{n{\isadigit{2}}pr}\ {\isacharparenleft}{\kern0pt}{\isasymlambda}\isabound{x}\ \isabound{y}{\isachardot}{\kern0pt}\ {\isasymlbrace}\isaconst{try{\isacharunderscore}{\kern0pt}rule}\ \isaconst{adr{\isacharunderscore}{\kern0pt}derives}\ \isabound{x}\ \isabound{y}{\isasymrbrace}{\isacharparenright}{\kern0pt}\ {\isasymand}\ {\isacharparenleft}{\kern0pt}{\isasymforall}\isabound{c}{\isachardot}{\kern0pt}\ \isaconst{wft}\ \isabound{c}\ {\isasymlongrightarrow}\ \isaconst{prf{\isacharunderscore}{\kern0pt}derives{\isachardot}{\kern0pt}entails}\ \isaconst{adr{\isacharunderscore}{\kern0pt}derives}\ {\isasymemptyset}\ \isabound{c}\ {\isacharequal}{\kern0pt}\ {\isacharparenleft}{\kern0pt}{\isasymexists}\isabound{s}{\isachardot}{\kern0pt}\ \isaconst{gsem{\isachardot}{\kern0pt}gwosr}\ \isaconst{adr{\isacharunderscore}{\kern0pt}derives}\ \isabound{s}\ \isabound{c}\ {\isasymlbrace}\isaconst{True}{\isasymrbrace}{\isacharparenright}{\kern0pt}{\isacharparenright}{\kern0pt}{\isacharparenright}{\kern0pt}\ {\isasymand}\ \isaconst{prf{\isacharunderscore}{\kern0pt}derives{\isachardot}{\kern0pt}entails}\ \isaconst{adr{\isacharunderscore}{\kern0pt}derives}\ {\isasymemptyset}\ \isaconst{ConRGA}}%
}%
\SNIP{Hybrids-Paper-Statements:thm:pgf-adi-pg-ConIGA+1-0}{%
\isakeywordONE{thm}\isamarkupfalse%
\ pgf{\isacharunderscore}{\kern0pt}adi{\isacharunderscore}{\kern0pt}pg{\isacharunderscore}{\kern0pt}ConIGA%
\isanewline%
}%
\SNIP{Hybrids-Paper-Statements:thm:pgf-adi-pg-ConIGA+1-1}{%
\isa{{\isacharparenleft}{\kern0pt}\isaconst{gsem}\ \isaconst{adi{\isacharunderscore}{\kern0pt}derives}\ {\isasymand}\ \isaconst{n{\isadigit{2}}pr}\ {\isacharparenleft}{\kern0pt}{\isasymlambda}\isabound{x}\ \isabound{y}{\isachardot}{\kern0pt}\ {\isasymlbrace}\isaconst{try{\isacharunderscore}{\kern0pt}rule}\ \isaconst{adi{\isacharunderscore}{\kern0pt}derives}\ \isabound{x}\ \isabound{y}{\isasymrbrace}{\isacharparenright}{\kern0pt}\ {\isasymand}\ {\isacharparenleft}{\kern0pt}{\isasymforall}\isabound{c}{\isachardot}{\kern0pt}\ \isaconst{wft}\ \isabound{c}\ {\isasymlongrightarrow}\ \isaconst{prf{\isacharunderscore}{\kern0pt}derives{\isachardot}{\kern0pt}entails}\ \isaconst{adi{\isacharunderscore}{\kern0pt}derives}\ {\isasymemptyset}\ \isabound{c}\ {\isacharequal}{\kern0pt}\ {\isacharparenleft}{\kern0pt}{\isasymexists}\isabound{s}{\isachardot}{\kern0pt}\ \isaconst{gsem{\isachardot}{\kern0pt}gwosr}\ \isaconst{adi{\isacharunderscore}{\kern0pt}derives}\ \isabound{s}\ \isabound{c}\ {\isasymlbrace}\isaconst{True}{\isasymrbrace}{\isacharparenright}{\kern0pt}{\isacharparenright}{\kern0pt}{\isacharparenright}{\kern0pt}\ {\isasymand}\ \isaconst{prf{\isacharunderscore}{\kern0pt}derives{\isachardot}{\kern0pt}entails}\ \isaconst{adi{\isacharunderscore}{\kern0pt}derives}\ {\isasymemptyset}\ \isaconst{ConIGA}}%
}%
\SNIP{Hybrids-Paper-Statements:thm:pgf-adr-halting-undecided+1-0}{%
\isakeywordONE{thm}\isamarkupfalse%
\ pgf{\isacharunderscore}{\kern0pt}adr{\isacharunderscore}{\kern0pt}halting{\isacharunderscore}{\kern0pt}undecided%
\isanewline%
}%
\SNIP{Hybrids-Paper-Statements:thm:pgf-adr-halting-undecided+1-1}{%
\isa{{\isasymexists}\isabound{x}{\isachardot}{\kern0pt}\ \isabound{x}\ {\isasymin}\ {\isacharminus}{\kern0pt}\ \isaconst{diagK}\ {\isasymand}\ {\isasymnot}\ \isaconst{prf{\isacharunderscore}{\kern0pt}derives{\isachardot}{\kern0pt}entails}\ \isaconst{adr{\isacharunderscore}{\kern0pt}derives}\ {\isasymemptyset}\ {\isacharparenleft}{\kern0pt}\isactrlbold A\ \isactrlbold {\isasymcdot}\ \isaconst{ofam}\ \isabound{x}\ \isactrlbold B{\isacharparenright}{\kern0pt}}%
}%
\SNIP{Hybrids-Paper-Statements:thm:pgf-adi-halting-undecided+1-0}{%
\isakeywordONE{thm}\isamarkupfalse%
\ pgf{\isacharunderscore}{\kern0pt}adi{\isacharunderscore}{\kern0pt}halting{\isacharunderscore}{\kern0pt}undecided%
\isanewline%
}%
\SNIP{Hybrids-Paper-Statements:thm:pgf-adi-halting-undecided+1-1}{%
\isa{{\isasymexists}\isabound{x}{\isachardot}{\kern0pt}\ \isabound{x}\ {\isasymin}\ {\isacharminus}{\kern0pt}\ \isaconst{diagK}\ {\isasymand}\ {\isasymnot}\ \isaconst{prf{\isacharunderscore}{\kern0pt}derives{\isachardot}{\kern0pt}entails}\ \isaconst{adi{\isacharunderscore}{\kern0pt}derives}\ {\isasymemptyset}\ {\isacharparenleft}{\kern0pt}\isactrlbold A\ \isactrlbold {\isasymcdot}\ \isaconst{ofam}\ \isabound{x}\ \isactrlbold B{\isacharparenright}{\kern0pt}}%
}%
\SNIP{Hybrids-Paper-Statements:setup:c8ca30e4bbd94eae+1-0-0}{%
hps{\isacharunderscore}{\kern0pt}prefer\ {\isacharbrackleft}{\kern0pt}{\isachardoublequote}{\kern0pt}gma{\isacharunderscore}{\kern0pt}ex{\isacharunderscore}{\kern0pt}A{\isadigit{0}}{\isachardoublequote}{\kern0pt}{\isacharcomma}{\kern0pt}\ {\isachardoublequote}{\kern0pt}gpg{\isacharunderscore}{\kern0pt}ctl{\isacharunderscore}{\kern0pt}idf{\isachardoublequote}{\kern0pt}{\isacharcomma}{\kern0pt}\ {\isachardoublequote}{\kern0pt}gmd{\isacharunderscore}{\kern0pt}NN{\isachardoublequote}{\kern0pt}{\isacharbrackright}{\kern0pt}%
}%
\SNIP{Hybrids-Paper-Statements:setup:c8ca30e4bbd94eae+1-0}{%
\isakeywordONE{setup}\isamarkupfalse%
\ {\Cartouche{Hybrids-Paper-Statements:setup:c8ca30e4bbd94eae+1}{0}{0}}%
\endisatagML
{\isafoldML}%
\isadelimML%
}%
\SNIP{Hybrids-Paper-Statements:context:rga+13-0}{%
\isakeywordONE{context}\isamarkupfalse%
\ rga%
}%
\SNIP{Hybrids-Paper-Statements:thm:gmd-num-code+1-0}{%
\isakeywordONE{thm}\isamarkupfalse%
\ gmd{\isacharunderscore}{\kern0pt}num{\isacharunderscore}{\kern0pt}code%
\isanewline%
}%
\SNIP{Hybrids-Paper-Statements:thm:gmd-num-code+1-1}{%
\isa{{\isasymemptyset}\ {\isasymturnstile}\ \isaconst{cmVal}\ {\isacharparenleft}{\kern0pt}\isaconst{gmkC}\ {\isacharparenleft}{\kern0pt}\isaconst{gms{\isacharunderscore}{\kern0pt}erO}\ {\isacharparenleft}{\kern0pt}\isaconst{gmd{\isacharunderscore}{\kern0pt}num}\ \isavar{k}{\isacharparenright}{\kern0pt}{\isacharparenright}{\kern0pt}\ {\isacharbrackleft}{\kern0pt}{\isacharbrackright}{\kern0pt}{\isacharparenright}{\kern0pt}\ {\isacharparenleft}{\kern0pt}\isactrlbold n\isavar{k}{\isacharparenright}{\kern0pt}}%
}%
\SNIP{Hybrids-Paper-Statements:thm:gmd-codeval-eq-any+1-0}{%
\isakeywordONE{thm}\isamarkupfalse%
\ gmd{\isacharunderscore}{\kern0pt}codeval{\isacharunderscore}{\kern0pt}eq{\isacharunderscore}{\kern0pt}any%
\isanewline%
}%
\SNIP{Hybrids-Paper-Statements:thm:gmd-codeval-eq-any+1-1}{%
\isa{\isaconst{gml{\isacharunderscore}{\kern0pt}der}\ {\isacharparenleft}{\kern0pt}\isaconst{JElEq}\ {\isacharbrackleft}{\kern0pt}{\isacharbrackright}{\kern0pt}\ \isavar{a}\ {\isacharparenleft}{\kern0pt}\isaconst{gmd{\isacharunderscore}{\kern0pt}num}\ \isavar{n}{\isacharparenright}{\kern0pt}\ \isaconst{gmlNat}{\isacharparenright}{\kern0pt}\ {\isasymLongrightarrow}\ {\isasymemptyset}\ {\isasymturnstile}\ \isaconst{cmVal}\ {\isacharparenleft}{\kern0pt}\isaconst{gmkC}\ {\isacharparenleft}{\kern0pt}\isaconst{gms{\isacharunderscore}{\kern0pt}erO}\ \isavar{a}{\isacharparenright}{\kern0pt}\ {\isacharbrackleft}{\kern0pt}{\isacharbrackright}{\kern0pt}{\isacharparenright}{\kern0pt}\ {\isacharparenleft}{\kern0pt}\isactrlbold n\isavar{n}{\isacharparenright}{\kern0pt}}%
}%
\SNIP{Hybrids-Paper-Statements:context:gzf-evalA+3-0}{%
\isakeywordONE{context}\isamarkupfalse%
\ gzf{\isacharunderscore}{\kern0pt}evalA%
}%
\SNIP{Hybrids-Paper-Statements:thm:gml-uZ-psat-total+1-0}{%
\isakeywordONE{thm}\isamarkupfalse%
\ gml{\isacharunderscore}{\kern0pt}uZ{\isacharunderscore}{\kern0pt}psat{\isacharunderscore}{\kern0pt}total%
\isanewline%
}%
\SNIP{Hybrids-Paper-Statements:thm:gml-uZ-psat-total+1-1}{%
\isa{\isaconst{gzf{\isacharunderscore}{\kern0pt}evalA}\ \isavar{mem}\ \isavar{memp}\ \isavar{mpair}\ \isavar{muni}\ \isavar{mpow}\ \isavar{mrep}\ \isavar{msep}\ \isavar{momg}\ \isavar{mch}\ \isavar{gzh}\ \isavar{gzv}\ {\isasymLongrightarrow}\ {\isasymexists}{\isacharbang}{\kern0pt}\isabound{b}{\isachardot}{\kern0pt}\ \isaconst{gzf{\isacharunderscore}{\kern0pt}frm{\isachardot}{\kern0pt}gml{\isacharunderscore}{\kern0pt}psat}\ \isavar{mem}\ \isavar{{\isasymeta}}\ \isaconst{gml{\isacharunderscore}{\kern0pt}uZ}\ \isabound{b}\isasep\isanewline%
}%
\SNIP{Hybrids-Paper-Statements:thm:gml-uZ-psat-total+1-2}{%
\isaconst{gzf{\isacharunderscore}{\kern0pt}evalA}\ \isavar{mem}\ \isavar{memp}\ \isavar{mpair}\ \isavar{muni}\ \isavar{mpow}\ \isavar{mrep}\ \isavar{msep}\ \isavar{momg}\ \isavar{mch}\ \isavar{gzh}\ \isavar{gzv}\ {\isasymLongrightarrow}\ {\isasymexists}{\isacharbang}{\kern0pt}\isabound{b}{\isachardot}{\kern0pt}\ \isaconst{gzf{\isacharunderscore}{\kern0pt}frm{\isachardot}{\kern0pt}gml{\isacharunderscore}{\kern0pt}psat}\ \isavar{mem}\ \isavar{{\isasymeta}}\ \isaconst{gml{\isacharunderscore}{\kern0pt}uZF}\ \isabound{b}}%
}%
\SNIP{Hybrids-Paper-Statements:setup:d240e7ab69198e4e+2-0-0}{%
hps{\isacharunderscore}{\kern0pt}prefer\ {\isacharbrackleft}{\kern0pt}{\isachardoublequote}{\kern0pt}gma{\isacharunderscore}{\kern0pt}ex{\isacharunderscore}{\kern0pt}A{\isadigit{0}}{\isachardoublequote}{\kern0pt}{\isacharcomma}{\kern0pt}\ {\isachardoublequote}{\kern0pt}gpg{\isacharunderscore}{\kern0pt}ctl{\isacharunderscore}{\kern0pt}idf{\isachardoublequote}{\kern0pt}{\isacharcomma}{\kern0pt}\ {\isachardoublequote}{\kern0pt}gpg{\isacharunderscore}{\kern0pt}ctl{\isacharunderscore}{\kern0pt}PiNN{\isachardoublequote}{\kern0pt}{\isacharbrackright}{\kern0pt}%
}%
\SNIP{Hybrids-Paper-Statements:setup:d240e7ab69198e4e+2-0}{%
\isakeywordONE{setup}\isamarkupfalse%
\ {\Cartouche{Hybrids-Paper-Statements:setup:d240e7ab69198e4e+2}{0}{0}}%
\endisatagML
{\isafoldML}%
\isadelimML
\endisadelimML%
}%
\SNIP{Hybrids-Paper-Statements:context:gcalc-ati+2-0}{%
\isakeywordONE{context}\isamarkupfalse%
\ gcalc{\isacharunderscore}{\kern0pt}ati%
}%
\SNIP{Hybrids-Paper-Statements:thm:ati-cert-unsound-0}{%
\isakeywordONE{thm}\isamarkupfalse%
\ ati{\isacharunderscore}{\kern0pt}cert{\isacharunderscore}{\kern0pt}unsound%
\isanewline%
}%
\SNIP{Hybrids-Paper-Statements:thm:ati-cert-unsound-1}{%
\isa{{\isasymlbrakk}{\isasymAnd}\isabound{x}{\isachardot}{\kern0pt}\ {\isasymemptyset}\ {\isasymturnstile}\ \isaconst{rga{\isachardot}{\kern0pt}ouniv}\ \isabound{x}\ {\isasymLongrightarrow}\ \isabound{x}\ {\isasymin}\ {\isacharminus}{\kern0pt}\ \isaconst{diagK}{\isacharsemicolon}{\kern0pt}\ \isaconst{renp}\ {\isacharparenleft}{\kern0pt}{\isasymlambda}\isabound{x}{\isachardot}{\kern0pt}\ {\isasymemptyset}\ {\isasymturnstile}\ \isaconst{rga{\isachardot}{\kern0pt}ouniv}\ \isabound{x}{\isacharparenright}{\kern0pt}{\isacharsemicolon}{\kern0pt}\ {\isasymAnd}\isabound{w}{\isachardot}{\kern0pt}\ \isavar{Tr}\ {\isacharparenleft}{\kern0pt}\isactrlbold A\ \isactrlbold {\isasymcdot}\ \isabound{w}{\isacharparenright}{\kern0pt}\ {\isasymLongrightarrow}\ {\isacharbraceleft}{\kern0pt}{\isacharbar}{\kern0pt}\isactrlbold v\isactrlsub {\isadigit{0}}\ \isactrlbold N{\isacharbar}{\kern0pt}{\isacharbraceright}{\kern0pt}\ {\isasymturnstile}\ {\isacharparenleft}{\kern0pt}{\isasymupharpoonleft}\isabound{w}{\isacharparenright}{\kern0pt}\ \isactrlbold {\isasymcdot}\ \isactrlbold v\isactrlsub {\isadigit{0}}{\isacharsemicolon}{\kern0pt}\ {\isasymAnd}\isabound{w}{\isachardot}{\kern0pt}\ \isavar{Fa}\ {\isacharparenleft}{\kern0pt}\isactrlbold A\ \isactrlbold {\isasymcdot}\ \isabound{w}{\isacharparenright}{\kern0pt}\ {\isasymLongrightarrow}\ {\isasymexists}\isabound{n}{\isachardot}{\kern0pt}\ \isavar{Fa}\ {\isacharparenleft}{\kern0pt}\isabound{w}\ \isactrlbold {\isasymcdot}\ {\isacharparenleft}{\kern0pt}\isactrlbold n\isabound{n}{\isacharparenright}{\kern0pt}{\isacharparenright}{\kern0pt}{\isacharsemicolon}{\kern0pt}\ {\isasymAnd}\isabound{a}\ \isabound{b}{\isachardot}{\kern0pt}\ \isavar{Tr}\ {\isacharparenleft}{\kern0pt}\isabound{a}\ \isactrlbold {\isasymor}\ \isabound{b}{\isacharparenright}{\kern0pt}\ {\isasymLongrightarrow}\ \isavar{Tr}\ \isabound{a}\ {\isasymor}\ \isavar{Tr}\ \isabound{b}{\isacharsemicolon}{\kern0pt}\ {\isasymAnd}\isabound{a}{\isachardot}{\kern0pt}\ \isavar{Tr}\ {\isacharparenleft}{\kern0pt}\isactrlbold {\isasymnot}\isabound{a}{\isacharparenright}{\kern0pt}\ {\isasymLongrightarrow}\ \isavar{Fa}\ \isabound{a}{\isacharsemicolon}{\kern0pt}\ {\isasymAnd}\isabound{t}{\isachardot}{\kern0pt}\ \isavar{Fa}\ \isabound{t}\ {\isasymLongrightarrow}\ {\isasymnot}\ \isavar{Tr}\ \isabound{t}{\isacharsemicolon}{\kern0pt}\ {\isasymAnd}\isabound{c}{\isachardot}{\kern0pt}\ \isaconst{prf{\isacharunderscore}{\kern0pt}derives{\isachardot}{\kern0pt}entails}\ \isaconst{rga{\isachardot}{\kern0pt}derives}\ {\isasymemptyset}\ \isabound{c}\ {\isasymLongrightarrow}\ \isavar{Tr}\ \isabound{c}{\isasymrbrakk}\ {\isasymLongrightarrow}\ {\isasymexists}\isabound{x}{\isachardot}{\kern0pt}\ \isabound{x}\ {\isasymin}\ {\isacharminus}{\kern0pt}\ \isaconst{diagK}\ {\isasymand}\ {\isasymemptyset}\ {\isasymturnstile}\ \isactrlbold A\ \isactrlbold {\isasymcdot}\ \isaconst{rga{\isachardot}{\kern0pt}ofam}\ \isabound{x}\ \isactrlbold B\ {\isasymand}\ {\isasymnot}\ \isavar{Tr}\ {\isacharparenleft}{\kern0pt}\isactrlbold A\ \isactrlbold {\isasymcdot}\ \isaconst{rga{\isachardot}{\kern0pt}ofam}\ \isabound{x}\ \isactrlbold B{\isacharparenright}{\kern0pt}}%
}%
\SNIP{Hybrids-Paper-Statements:thm:gz-zf-embed-hf-0}{%
\isakeywordONE{thm}\isamarkupfalse%
\ gz{\isacharunderscore}{\kern0pt}zf{\isacharunderscore}{\kern0pt}embed{\isacharunderscore}{\kern0pt}hf%
\isanewline%
}%
\SNIP{Hybrids-Paper-Statements:thm:gz-zf-embed-hf-1}{%
\isa{{\isasymlbrakk}\isaconst{prf{\isacharunderscore}{\kern0pt}derives{\isachardot}{\kern0pt}valid}\ {\isacharparenleft}{\kern0pt}\isaconst{gz{\isacharunderscore}{\kern0pt}zder}\ {\isacharparenleft}{\kern0pt}{\isasymlambda}{\isacharunderscore}{\kern0pt}{\isachardot}{\kern0pt}\ \isaconst{True}{\isacharparenright}{\kern0pt}\ {\isacharparenleft}{\kern0pt}{\isasymlambda}\isabound{c}{\isachardot}{\kern0pt}\ \isabound{c}\ {\isasymnoteq}\ \isaconst{zf{\isacharunderscore}{\kern0pt}syntax{\isachardot}{\kern0pt}zf{\isacharunderscore}{\kern0pt}inf}\ {\isasymlbrace}\isaconst{roNot}{\isasymrbrace}\ {\isasymlbrace}\isaconst{roOr}{\isasymrbrace}\ {\isasymlbrace}\isaconst{roEq}{\isasymrbrace}\ {\isadigit{1}}{\isadigit{0}}\ {\isadigit{1}}{\isadigit{1}}{\isacharparenright}{\kern0pt}\ \isavar{wac}{\isacharparenright}{\kern0pt}\ \isavar{P}{\isacharsemicolon}{\kern0pt}\ \isaconst{zf{\isacharunderscore}{\kern0pt}syntax{\isachardot}{\kern0pt}zz{\isacharunderscore}{\kern0pt}zwf{\isacharunderscore}{\kern0pt}prf}\ {\isasymlbrace}\isaconst{roNot}{\isasymrbrace}\ {\isasymlbrace}\isaconst{roOr}{\isasymrbrace}\ {\isasymlbrace}\isaconst{roEq}{\isasymrbrace}\ {\isadigit{1}}{\isadigit{0}}\ {\isadigit{1}}{\isadigit{1}}\ \isavar{P}{\isacharsemicolon}{\kern0pt}\ \isavar{P}\ {\isasymC}{\isasymlbrakk}\isavar{{\isasymGamma}}\ {\isasymturnstile}\ \isavar{c}{\isasymrbrakk}{\isasymrbrakk}\ {\isasymLongrightarrow}\ \isaconst{hfR{\isachardot}{\kern0pt}gw{\isachardot}{\kern0pt}gz{\isacharunderscore}{\kern0pt}J}\ \isavar{{\isasymGamma}}\ \isavar{c}}%
}%
\SNIP{Hybrids-Paper-Statements:thm:ir-allTI-0}{%
\isakeywordONE{thm}\isamarkupfalse%
\ ir{\isacharunderscore}{\kern0pt}allTI%
\isanewline%
}%
\SNIP{Hybrids-Paper-Statements:thm:ir-allTI-1}{%
\isa{\isavar{{\isasymGamma}}\ {\isasymturnstile}\ \isactrlbold A\ \isactrlbold {\isasymcdot}\ {\isacharparenleft}{\kern0pt}\isactrlbold {\isasymlambda}{\isacharparenleft}{\kern0pt}{\isacharparenleft}{\kern0pt}{\isasymupharpoonleft}\isavar{u}{\isacharparenright}{\kern0pt}\ \isactrlbold {\isasymcdot}\ \isactrlbold v\isactrlsub {\isadigit{0}}\ \isactrlbold B{\isacharparenright}{\kern0pt}{\isacharparenright}{\kern0pt}\ {\isasymLongrightarrow}\ \isavar{{\isasymGamma}}\ {\isasymturnstile}\ \isactrlbold A\ \isactrlbold {\isasymcdot}\ \isavar{u}\ \isactrlbold B}%
}%
\SNIP{Hybrids-Paper-Statements:thm:ir-allTI-open-0}{%
\isakeywordONE{thm}\isamarkupfalse%
\ ir{\isacharunderscore}{\kern0pt}allTI{\isacharunderscore}{\kern0pt}open%
\isanewline%
}%
\SNIP{Hybrids-Paper-Statements:thm:ir-allTI-open-1}{%
\isa{\isactrlbold v\isactrlsub {\isadigit{0}}\ \isactrlbold N\ {\isasymtriangleright}\ {\isasymupharpoonleft}\isavar{{\isasymGamma}}\ {\isasymturnstile}\ \isavar{c}\ \isactrlbold B\ {\isasymLongrightarrow}\ \isavar{{\isasymGamma}}\ {\isasymturnstile}\ \isactrlbold A\ \isactrlbold {\isasymcdot}\ {\isacharparenleft}{\kern0pt}\isactrlbold {\isasymlambda}\isavar{c}{\isacharparenright}{\kern0pt}\ \isactrlbold B}%
}%
\SNIP{Hybrids-Paper-Statements:context:rga+14-0}{%
\isakeywordONE{context}\isamarkupfalse%
\ rga%
}%
\SNIP{Hybrids-Paper-Statements:thm:cert-sem-gap-0}{%
\isakeywordONE{thm}\isamarkupfalse%
\ cert{\isacharunderscore}{\kern0pt}sem{\isacharunderscore}{\kern0pt}gap%
\isanewline%
}%
\SNIP{Hybrids-Paper-Statements:thm:cert-sem-gap-1}{%
\isa{{\isasymlbrakk}{\isasymAnd}\isabound{w}{\isachardot}{\kern0pt}\ \isavar{Tr}\ {\isacharparenleft}{\kern0pt}\isactrlbold A\ \isactrlbold {\isasymcdot}\ \isabound{w}{\isacharparenright}{\kern0pt}\ {\isasymLongrightarrow}\ \isavar{Cert}\ \isabound{w}{\isacharsemicolon}{\kern0pt}\ {\isasymAnd}\isabound{w}{\isachardot}{\kern0pt}\ \isavar{Fa}\ {\isacharparenleft}{\kern0pt}\isactrlbold A\ \isactrlbold {\isasymcdot}\ \isabound{w}{\isacharparenright}{\kern0pt}\ {\isasymLongrightarrow}\ {\isasymexists}\isabound{n}{\isachardot}{\kern0pt}\ \isavar{Fa}\ {\isacharparenleft}{\kern0pt}\isabound{w}\ \isactrlbold {\isasymcdot}\ {\isacharparenleft}{\kern0pt}\isactrlbold n\isabound{n}{\isacharparenright}{\kern0pt}{\isacharparenright}{\kern0pt}{\isacharsemicolon}{\kern0pt}\ {\isasymAnd}\isabound{x}\ \isabound{n}{\isachardot}{\kern0pt}\ \isavar{Fa}\ {\isacharparenleft}{\kern0pt}\isavar{u}\ \isabound{x}\ \isactrlbold {\isasymcdot}\ {\isacharparenleft}{\kern0pt}\isactrlbold n\isabound{n}{\isacharparenright}{\kern0pt}{\isacharparenright}{\kern0pt}\ {\isasymLongrightarrow}\ \isabound{x}\ {\isasymnotin}\ \isavar{NH}{\isacharsemicolon}{\kern0pt}\ {\isasymAnd}\isabound{x}{\isachardot}{\kern0pt}\ \isavar{Cert}\ {\isacharparenleft}{\kern0pt}\isavar{u}\ \isabound{x}{\isacharparenright}{\kern0pt}\ {\isasymLongrightarrow}\ \isavar{D}\ \isabound{x}{\isacharsemicolon}{\kern0pt}\ {\isasymAnd}\isabound{x}{\isachardot}{\kern0pt}\ \isavar{D}\ \isabound{x}\ {\isasymLongrightarrow}\ \isabound{x}\ {\isasymin}\ \isavar{NH}{\isacharsemicolon}{\kern0pt}\ \isaconst{renp}\ \isavar{D}{\isacharsemicolon}{\kern0pt}\ {\isasymnot}\ \isaconst{rens}\ \isavar{NH}{\isasymrbrakk}\ {\isasymLongrightarrow}\ {\isasymexists}\isabound{x}{\isachardot}{\kern0pt}\ \isabound{x}\ {\isasymin}\ \isavar{NH}\ {\isasymand}\ {\isasymnot}\ \isavar{Tr}\ {\isacharparenleft}{\kern0pt}\isactrlbold A\ \isactrlbold {\isasymcdot}\ \isavar{u}\ \isabound{x}{\isacharparenright}{\kern0pt}\ {\isasymand}\ {\isasymnot}\ \isavar{Fa}\ {\isacharparenleft}{\kern0pt}\isactrlbold A\ \isactrlbold {\isasymcdot}\ \isavar{u}\ \isabound{x}{\isacharparenright}{\kern0pt}}%
}%
\SNIP{Hybrids-Paper-Statements:thm:hat-cert-gen-0}{%
\isakeywordONE{thm}\isamarkupfalse%
\ hat{\isacharunderscore}{\kern0pt}cert{\isacharunderscore}{\kern0pt}gen%
\isanewline%
}%
\SNIP{Hybrids-Paper-Statements:thm:hat-cert-gen-1}{%
\isa{{\isasymlbrakk}\isaconst{renp}\ {\isacharparenleft}{\kern0pt}{\isasymlambda}\isabound{x}{\isachardot}{\kern0pt}\ \isavar{ent}\ {\isasymemptyset}\ {\isacharparenleft}{\kern0pt}\isaconst{ouniv}\ \isabound{x}{\isacharparenright}{\kern0pt}{\isacharparenright}{\kern0pt}{\isacharsemicolon}{\kern0pt}\ {\isasymAnd}\isabound{c}{\isachardot}{\kern0pt}\ {\isasymemptyset}\ {\isasymturnstile}\ \isabound{c}\ {\isasymLongrightarrow}\ \isavar{ent}\ {\isasymemptyset}\ \isabound{c}{\isacharsemicolon}{\kern0pt}\ {\isasymAnd}\isabound{x}{\isachardot}{\kern0pt}\ \isavar{ent}\ {\isacharbraceleft}{\kern0pt}{\isacharbar}{\kern0pt}\isactrlbold v\isactrlsub {\isadigit{0}}\ \isactrlbold N{\isacharbar}{\kern0pt}{\isacharbraceright}{\kern0pt}\ {\isacharparenleft}{\kern0pt}{\isacharparenleft}{\kern0pt}{\isasymupharpoonleft}\isaconst{ofam}\ \isabound{x}{\isacharparenright}{\kern0pt}\ \isactrlbold {\isasymcdot}\ \isactrlbold v\isactrlsub {\isadigit{0}}{\isacharparenright}{\kern0pt}\ {\isasymLongrightarrow}\ \isavar{ent}\ {\isasymemptyset}\ {\isacharparenleft}{\kern0pt}\isactrlbold A\ \isactrlbold {\isasymcdot}\ \isaconst{ofam}\ \isabound{x}{\isacharparenright}{\kern0pt}{\isacharsemicolon}{\kern0pt}\ {\isasymAnd}\isabound{x}{\isachardot}{\kern0pt}\ \isavar{ent}\ {\isasymemptyset}\ {\isacharparenleft}{\kern0pt}\isactrlbold A\ \isactrlbold {\isasymcdot}\ \isaconst{ofam}\ \isabound{x}\ \isactrlbold B{\isacharparenright}{\kern0pt}{\isacharsemicolon}{\kern0pt}\ {\isasymAnd}\isabound{w}{\isachardot}{\kern0pt}\ \isavar{Tr}\ {\isacharparenleft}{\kern0pt}\isactrlbold A\ \isactrlbold {\isasymcdot}\ \isabound{w}{\isacharparenright}{\kern0pt}\ {\isasymLongrightarrow}\ \isavar{ent}\ {\isacharbraceleft}{\kern0pt}{\isacharbar}{\kern0pt}\isactrlbold v\isactrlsub {\isadigit{0}}\ \isactrlbold N{\isacharbar}{\kern0pt}{\isacharbraceright}{\kern0pt}\ {\isacharparenleft}{\kern0pt}{\isacharparenleft}{\kern0pt}{\isasymupharpoonleft}\isabound{w}{\isacharparenright}{\kern0pt}\ \isactrlbold {\isasymcdot}\ \isactrlbold v\isactrlsub {\isadigit{0}}{\isacharparenright}{\kern0pt}{\isacharsemicolon}{\kern0pt}\ {\isasymAnd}\isabound{w}{\isachardot}{\kern0pt}\ \isavar{Fa}\ {\isacharparenleft}{\kern0pt}\isactrlbold A\ \isactrlbold {\isasymcdot}\ \isabound{w}{\isacharparenright}{\kern0pt}\ {\isasymLongrightarrow}\ {\isasymexists}\isabound{n}{\isachardot}{\kern0pt}\ \isavar{Fa}\ {\isacharparenleft}{\kern0pt}\isabound{w}\ \isactrlbold {\isasymcdot}\ {\isacharparenleft}{\kern0pt}\isactrlbold n\isabound{n}{\isacharparenright}{\kern0pt}{\isacharparenright}{\kern0pt}{\isacharsemicolon}{\kern0pt}\ {\isasymAnd}\isabound{a}\ \isabound{b}{\isachardot}{\kern0pt}\ \isavar{Tr}\ {\isacharparenleft}{\kern0pt}\isabound{a}\ \isactrlbold {\isasymor}\ \isabound{b}{\isacharparenright}{\kern0pt}\ {\isasymLongrightarrow}\ \isavar{Tr}\ \isabound{a}\ {\isasymor}\ \isavar{Tr}\ \isabound{b}{\isacharsemicolon}{\kern0pt}\ {\isasymAnd}\isabound{a}{\isachardot}{\kern0pt}\ \isavar{Tr}\ {\isacharparenleft}{\kern0pt}\isactrlbold {\isasymnot}\isabound{a}{\isacharparenright}{\kern0pt}\ {\isasymLongrightarrow}\ \isavar{Fa}\ \isabound{a}{\isacharsemicolon}{\kern0pt}\ {\isasymAnd}\isabound{t}{\isachardot}{\kern0pt}\ \isavar{Fa}\ \isabound{t}\ {\isasymLongrightarrow}\ {\isasymnot}\ \isavar{Tr}\ \isabound{t}{\isacharsemicolon}{\kern0pt}\ {\isasymAnd}\isabound{c}{\isachardot}{\kern0pt}\ {\isasymemptyset}\ {\isasymturnstile}\ \isabound{c}\ {\isasymLongrightarrow}\ \isavar{Tr}\ \isabound{c}{\isasymrbrakk}\ {\isasymLongrightarrow}\ {\isasymexists}\isabound{c}{\isachardot}{\kern0pt}\ \isaconst{wft}\ \isabound{c}\ {\isasymand}\ \isaconst{Syntax{\isacharunderscore}{\kern0pt}Term{\isachardot}{\kern0pt}closed}\ \isabound{c}\ {\isasymand}\ \isavar{ent}\ {\isasymemptyset}\ \isabound{c}\ {\isasymand}\ {\isasymnot}\ \isavar{Tr}\ \isabound{c}}%
}%
\SNIP{Hybrids-Paper-Statements:thm:hat-cert-gen-witness-0}{%
\isakeywordONE{thm}\isamarkupfalse%
\ hat{\isacharunderscore}{\kern0pt}cert{\isacharunderscore}{\kern0pt}gen{\isacharunderscore}{\kern0pt}witness%
\isanewline%
}%
\SNIP{Hybrids-Paper-Statements:thm:hat-cert-gen-witness-1}{%
\isa{{\isasymlbrakk}\isaconst{renp}\ {\isacharparenleft}{\kern0pt}{\isasymlambda}\isabound{x}{\isachardot}{\kern0pt}\ \isavar{ent}\ {\isasymemptyset}\ {\isacharparenleft}{\kern0pt}\isaconst{ouniv}\ \isabound{x}{\isacharparenright}{\kern0pt}{\isacharparenright}{\kern0pt}{\isacharsemicolon}{\kern0pt}\ {\isasymAnd}\isabound{c}{\isachardot}{\kern0pt}\ {\isasymemptyset}\ {\isasymturnstile}\ \isabound{c}\ {\isasymLongrightarrow}\ \isavar{ent}\ {\isasymemptyset}\ \isabound{c}{\isacharsemicolon}{\kern0pt}\ {\isasymAnd}\isabound{x}{\isachardot}{\kern0pt}\ \isavar{ent}\ {\isacharbraceleft}{\kern0pt}{\isacharbar}{\kern0pt}\isactrlbold v\isactrlsub {\isadigit{0}}\ \isactrlbold N{\isacharbar}{\kern0pt}{\isacharbraceright}{\kern0pt}\ {\isacharparenleft}{\kern0pt}{\isacharparenleft}{\kern0pt}{\isasymupharpoonleft}\isaconst{ofam}\ \isabound{x}{\isacharparenright}{\kern0pt}\ \isactrlbold {\isasymcdot}\ \isactrlbold v\isactrlsub {\isadigit{0}}{\isacharparenright}{\kern0pt}\ {\isasymLongrightarrow}\ \isavar{ent}\ {\isasymemptyset}\ {\isacharparenleft}{\kern0pt}\isactrlbold A\ \isactrlbold {\isasymcdot}\ \isaconst{ofam}\ \isabound{x}{\isacharparenright}{\kern0pt}{\isacharsemicolon}{\kern0pt}\ {\isasymAnd}\isabound{x}{\isachardot}{\kern0pt}\ \isavar{ent}\ {\isasymemptyset}\ {\isacharparenleft}{\kern0pt}\isactrlbold A\ \isactrlbold {\isasymcdot}\ \isaconst{ofam}\ \isabound{x}\ \isactrlbold B{\isacharparenright}{\kern0pt}{\isacharsemicolon}{\kern0pt}\ {\isasymAnd}\isabound{w}{\isachardot}{\kern0pt}\ \isavar{Tr}\ {\isacharparenleft}{\kern0pt}\isactrlbold A\ \isactrlbold {\isasymcdot}\ \isabound{w}{\isacharparenright}{\kern0pt}\ {\isasymLongrightarrow}\ \isavar{ent}\ {\isacharbraceleft}{\kern0pt}{\isacharbar}{\kern0pt}\isactrlbold v\isactrlsub {\isadigit{0}}\ \isactrlbold N{\isacharbar}{\kern0pt}{\isacharbraceright}{\kern0pt}\ {\isacharparenleft}{\kern0pt}{\isacharparenleft}{\kern0pt}{\isasymupharpoonleft}\isabound{w}{\isacharparenright}{\kern0pt}\ \isactrlbold {\isasymcdot}\ \isactrlbold v\isactrlsub {\isadigit{0}}{\isacharparenright}{\kern0pt}{\isacharsemicolon}{\kern0pt}\ {\isasymAnd}\isabound{w}{\isachardot}{\kern0pt}\ \isavar{Fa}\ {\isacharparenleft}{\kern0pt}\isactrlbold A\ \isactrlbold {\isasymcdot}\ \isabound{w}{\isacharparenright}{\kern0pt}\ {\isasymLongrightarrow}\ {\isasymexists}\isabound{n}{\isachardot}{\kern0pt}\ \isavar{Fa}\ {\isacharparenleft}{\kern0pt}\isabound{w}\ \isactrlbold {\isasymcdot}\ {\isacharparenleft}{\kern0pt}\isactrlbold n\isabound{n}{\isacharparenright}{\kern0pt}{\isacharparenright}{\kern0pt}{\isacharsemicolon}{\kern0pt}\ {\isasymAnd}\isabound{a}\ \isabound{b}{\isachardot}{\kern0pt}\ \isavar{Tr}\ {\isacharparenleft}{\kern0pt}\isabound{a}\ \isactrlbold {\isasymor}\ \isabound{b}{\isacharparenright}{\kern0pt}\ {\isasymLongrightarrow}\ \isavar{Tr}\ \isabound{a}\ {\isasymor}\ \isavar{Tr}\ \isabound{b}{\isacharsemicolon}{\kern0pt}\ {\isasymAnd}\isabound{a}{\isachardot}{\kern0pt}\ \isavar{Tr}\ {\isacharparenleft}{\kern0pt}\isactrlbold {\isasymnot}\isabound{a}{\isacharparenright}{\kern0pt}\ {\isasymLongrightarrow}\ \isavar{Fa}\ \isabound{a}{\isacharsemicolon}{\kern0pt}\ {\isasymAnd}\isabound{t}{\isachardot}{\kern0pt}\ \isavar{Fa}\ \isabound{t}\ {\isasymLongrightarrow}\ {\isasymnot}\ \isavar{Tr}\ \isabound{t}{\isacharsemicolon}{\kern0pt}\ {\isasymAnd}\isabound{c}{\isachardot}{\kern0pt}\ {\isasymemptyset}\ {\isasymturnstile}\ \isabound{c}\ {\isasymLongrightarrow}\ \isavar{Tr}\ \isabound{c}{\isasymrbrakk}\ {\isasymLongrightarrow}\ {\isasymexists}\isabound{x}{\isachardot}{\kern0pt}\ \isabound{x}\ {\isasymin}\ {\isacharminus}{\kern0pt}\ \isaconst{diagK}\ {\isasymand}\ \isavar{ent}\ {\isasymemptyset}\ {\isacharparenleft}{\kern0pt}\isactrlbold A\ \isactrlbold {\isasymcdot}\ \isaconst{ofam}\ \isabound{x}\ \isactrlbold B{\isacharparenright}{\kern0pt}\ {\isasymand}\ {\isasymnot}\ \isavar{Tr}\ {\isacharparenleft}{\kern0pt}\isactrlbold A\ \isactrlbold {\isasymcdot}\ \isaconst{ofam}\ \isabound{x}\ \isactrlbold B{\isacharparenright}{\kern0pt}\ {\isasymor}\ \isabound{x}\ {\isasymnotin}\ {\isacharminus}{\kern0pt}\ \isaconst{diagK}\ {\isasymand}\ \isavar{ent}\ {\isasymemptyset}\ {\isacharparenleft}{\kern0pt}\isaconst{ouniv}\ \isabound{x}{\isacharparenright}{\kern0pt}\ {\isasymand}\ {\isasymnot}\ \isavar{Tr}\ {\isacharparenleft}{\kern0pt}\isaconst{ouniv}\ \isabound{x}{\isacharparenright}{\kern0pt}}%
}%
\SNIP{Hybrids-Paper-Statements:thm:hat-not-cert-sound-gen-0}{%
\isakeywordONE{thm}\isamarkupfalse%
\ hat{\isacharunderscore}{\kern0pt}not{\isacharunderscore}{\kern0pt}cert{\isacharunderscore}{\kern0pt}sound{\isacharunderscore}{\kern0pt}gen%
\isanewline%
}%
\SNIP{Hybrids-Paper-Statements:thm:hat-not-cert-sound-gen-1}{%
\isa{{\isasymlbrakk}\isaconst{renp}\ {\isacharparenleft}{\kern0pt}{\isasymlambda}\isabound{x}{\isachardot}{\kern0pt}\ \isavar{ent}\ {\isasymemptyset}\ {\isacharparenleft}{\kern0pt}\isaconst{ouniv}\ \isabound{x}{\isacharparenright}{\kern0pt}{\isacharparenright}{\kern0pt}{\isacharsemicolon}{\kern0pt}\ {\isasymAnd}\isabound{c}{\isachardot}{\kern0pt}\ {\isasymemptyset}\ {\isasymturnstile}\ \isabound{c}\ {\isasymLongrightarrow}\ \isavar{ent}\ {\isasymemptyset}\ \isabound{c}{\isacharsemicolon}{\kern0pt}\ {\isasymAnd}\isabound{x}{\isachardot}{\kern0pt}\ \isavar{ent}\ {\isacharbraceleft}{\kern0pt}{\isacharbar}{\kern0pt}\isactrlbold v\isactrlsub {\isadigit{0}}\ \isactrlbold N{\isacharbar}{\kern0pt}{\isacharbraceright}{\kern0pt}\ {\isacharparenleft}{\kern0pt}{\isacharparenleft}{\kern0pt}{\isasymupharpoonleft}\isaconst{ofam}\ \isabound{x}{\isacharparenright}{\kern0pt}\ \isactrlbold {\isasymcdot}\ \isactrlbold v\isactrlsub {\isadigit{0}}{\isacharparenright}{\kern0pt}\ {\isasymLongrightarrow}\ \isavar{ent}\ {\isasymemptyset}\ {\isacharparenleft}{\kern0pt}\isactrlbold A\ \isactrlbold {\isasymcdot}\ \isaconst{ofam}\ \isabound{x}{\isacharparenright}{\kern0pt}{\isacharsemicolon}{\kern0pt}\ {\isasymAnd}\isabound{x}{\isachardot}{\kern0pt}\ \isavar{ent}\ {\isasymemptyset}\ {\isacharparenleft}{\kern0pt}\isactrlbold A\ \isactrlbold {\isasymcdot}\ \isaconst{ofam}\ \isabound{x}\ \isactrlbold B{\isacharparenright}{\kern0pt}{\isacharsemicolon}{\kern0pt}\ {\isasymAnd}\isabound{w}{\isachardot}{\kern0pt}\ \isavar{Tr}\ {\isacharparenleft}{\kern0pt}\isactrlbold A\ \isactrlbold {\isasymcdot}\ \isabound{w}{\isacharparenright}{\kern0pt}\ {\isasymLongrightarrow}\ \isavar{ent}\ {\isacharbraceleft}{\kern0pt}{\isacharbar}{\kern0pt}\isactrlbold v\isactrlsub {\isadigit{0}}\ \isactrlbold N{\isacharbar}{\kern0pt}{\isacharbraceright}{\kern0pt}\ {\isacharparenleft}{\kern0pt}{\isacharparenleft}{\kern0pt}{\isasymupharpoonleft}\isabound{w}{\isacharparenright}{\kern0pt}\ \isactrlbold {\isasymcdot}\ \isactrlbold v\isactrlsub {\isadigit{0}}{\isacharparenright}{\kern0pt}{\isacharsemicolon}{\kern0pt}\ {\isasymAnd}\isabound{w}{\isachardot}{\kern0pt}\ \isavar{Fa}\ {\isacharparenleft}{\kern0pt}\isactrlbold A\ \isactrlbold {\isasymcdot}\ \isabound{w}{\isacharparenright}{\kern0pt}\ {\isasymLongrightarrow}\ {\isasymexists}\isabound{n}{\isachardot}{\kern0pt}\ \isavar{Fa}\ {\isacharparenleft}{\kern0pt}\isabound{w}\ \isactrlbold {\isasymcdot}\ {\isacharparenleft}{\kern0pt}\isactrlbold n\isabound{n}{\isacharparenright}{\kern0pt}{\isacharparenright}{\kern0pt}{\isacharsemicolon}{\kern0pt}\ {\isasymAnd}\isabound{a}\ \isabound{b}{\isachardot}{\kern0pt}\ \isavar{Tr}\ {\isacharparenleft}{\kern0pt}\isabound{a}\ \isactrlbold {\isasymor}\ \isabound{b}{\isacharparenright}{\kern0pt}\ {\isasymLongrightarrow}\ \isavar{Tr}\ \isabound{a}\ {\isasymor}\ \isavar{Tr}\ \isabound{b}{\isacharsemicolon}{\kern0pt}\ {\isasymAnd}\isabound{a}{\isachardot}{\kern0pt}\ \isavar{Tr}\ {\isacharparenleft}{\kern0pt}\isactrlbold {\isasymnot}\isabound{a}{\isacharparenright}{\kern0pt}\ {\isasymLongrightarrow}\ \isavar{Fa}\ \isabound{a}{\isacharsemicolon}{\kern0pt}\ {\isasymAnd}\isabound{t}{\isachardot}{\kern0pt}\ \isavar{Fa}\ \isabound{t}\ {\isasymLongrightarrow}\ {\isasymnot}\ \isavar{Tr}\ \isabound{t}{\isasymrbrakk}\ {\isasymLongrightarrow}\ {\isasymnot}\ {\isacharparenleft}{\kern0pt}{\isasymforall}\isabound{c}{\isachardot}{\kern0pt}\ \isavar{ent}\ {\isasymemptyset}\ \isabound{c}\ {\isasymlongrightarrow}\ \isavar{Tr}\ \isabound{c}{\isacharparenright}{\kern0pt}}%
}%
\SNIP{Hybrids-Paper-Statements:thm:omv-liar-unvalued-0}{%
\isakeywordONE{thm}\isamarkupfalse%
\ omv{\isacharunderscore}{\kern0pt}liar{\isacharunderscore}{\kern0pt}unvalued%
\isanewline%
}%
\SNIP{Hybrids-Paper-Statements:thm:omv-liar-unvalued-1}{%
\isa{{\isasymnot}\ \isaconst{omv}\ \isaconst{trmLiar}\ \isavar{r}}%
}%
\SNIP{Hybrids-Paper-Statements:thm:rga-liar-lem-explosive-0}{%
\isakeywordONE{thm}\isamarkupfalse%
\ rga{\isacharunderscore}{\kern0pt}liar{\isacharunderscore}{\kern0pt}lem{\isacharunderscore}{\kern0pt}explosive%
\isanewline%
}%
\SNIP{Hybrids-Paper-Statements:thm:rga-liar-lem-explosive-1}{%
\isa{\isaconst{wft}\ \isavar{c}\ {\isasymLongrightarrow}\ \isaconst{trmLiar}\ \isactrlbold {\isasymor}\ \isactrlbold {\isasymnot}\isaconst{trmLiar}\ {\isasymtriangleright}\ \isavar{{\isasymGamma}}\ {\isasymturnstile}\ \isavar{c}}%
}%
\SNIP{Hybrids-Paper-Statements:thm:adr-adopt-0}{%
\isakeywordONE{thm}\isamarkupfalse%
\ adr{\isacharunderscore}{\kern0pt}adopt%
\isanewline%
}%
\SNIP{Hybrids-Paper-Statements:thm:adr-adopt-1}{%
\isa{{\isasymlbrakk}\isaconst{prf{\isacharunderscore}{\kern0pt}derives{\isachardot}{\kern0pt}entails}\ \isaconst{adr{\isacharunderscore}{\kern0pt}derives}\ \isavar{{\isasymGamma}}\ {\isacharparenleft}{\kern0pt}\isaconst{adrW}\ \isavar{F}\ \isavar{u}{\isacharparenright}{\kern0pt}{\isacharsemicolon}{\kern0pt}\ \isaconst{wft}\ \isavar{u}{\isacharsemicolon}{\kern0pt}\ \isaconst{Syntax{\isacharunderscore}{\kern0pt}Term{\isachardot}{\kern0pt}closed}\ \isavar{u}{\isasymrbrakk}\ {\isasymLongrightarrow}\ \isaconst{prf{\isacharunderscore}{\kern0pt}derives{\isachardot}{\kern0pt}entails}\ \isaconst{adr{\isacharunderscore}{\kern0pt}derives}\ \isavar{{\isasymGamma}}\ {\isacharparenleft}{\kern0pt}\isactrlbold A\ \isactrlbold {\isasymcdot}\ \isavar{u}{\isacharparenright}{\kern0pt}}%
}%
\SNIP{Hybrids-Paper-Statements:thm:adr-adopt-omv-0}{%
\isakeywordONE{thm}\isamarkupfalse%
\ adr{\isacharunderscore}{\kern0pt}adopt{\isacharunderscore}{\kern0pt}omv%
\isanewline%
}%
\SNIP{Hybrids-Paper-Statements:thm:adr-adopt-omv-1}{%
\isa{{\isasymlbrakk}\isaconst{wft}\ \isavar{u}{\isacharsemicolon}{\kern0pt}\ \isaconst{Syntax{\isacharunderscore}{\kern0pt}Term{\isachardot}{\kern0pt}closed}\ \isavar{u}{\isacharsemicolon}{\kern0pt}\ \isaconst{omv}\ {\isacharparenleft}{\kern0pt}\isaconst{adrW}\ \isavar{F}\ \isavar{u}{\isacharparenright}{\kern0pt}\ {\isasymlbrace}\isaconst{True}{\isasymrbrace}{\isasymrbrakk}\ {\isasymLongrightarrow}\ \isaconst{omv}\ {\isacharparenleft}{\kern0pt}\isactrlbold A\ \isactrlbold {\isasymcdot}\ \isavar{u}{\isacharparenright}{\kern0pt}\ {\isasymlbrace}\isaconst{True}{\isasymrbrace}}%
}%
\SNIP{Hybrids-Paper-Statements:thm:adr-afree-matrix-0}{%
\isakeywordONE{thm}\isamarkupfalse%
\ adr{\isacharunderscore}{\kern0pt}afree{\isacharunderscore}{\kern0pt}matrix%
\isanewline%
}%
\SNIP{Hybrids-Paper-Statements:thm:adr-afree-matrix-1}{%
\isa{\isaconst{afree}\ {\isacharparenleft}{\kern0pt}\isaconst{iChk}\ {\isacharparenleft}{\kern0pt}\isaconst{cmp}\ \isavar{F}\ \isactrlbold {\isasymcdot}\ {\isacharparenleft}{\kern0pt}\isactrlbold n\isavar{n}{\isacharparenright}{\kern0pt}\ \isactrlbold {\isasymcdot}\ {\isacharparenleft}{\kern0pt}\isactrlbold n\isavar{n}{\isacharparenright}{\kern0pt}{\isacharparenright}{\kern0pt}\ {\isacharparenleft}{\kern0pt}\isaconst{adrInst}\ \isavar{u}\ {\isacharparenleft}{\kern0pt}\isactrlbold n\isavar{n}{\isacharparenright}{\kern0pt}{\isacharparenright}{\kern0pt}{\isacharparenright}{\kern0pt}}%
}%
\SNIP{Hybrids-Paper-Statements:thm:chkG-iChkD-accept-of-parts-0}{%
\isakeywordONE{thm}\isamarkupfalse%
\ chkG{\isacharunderscore}{\kern0pt}iChkD{\isacharunderscore}{\kern0pt}accept{\isacharunderscore}{\kern0pt}of{\isacharunderscore}{\kern0pt}parts%
\isanewline%
}%
\SNIP{Hybrids-Paper-Statements:thm:chkG-iChkD-accept-of-parts-1}{%
\isa{{\isasymlbrakk}{\isasymAnd}\isabound{P}\ \isabound{{\isasymGamma}}\ \isabound{c}{\isachardot}{\kern0pt}\ {\isacharparenleft}{\kern0pt}\isaconst{pr{\isadigit{2}}fi}\ \isavar{Dt}\ {\isasymlangle}{\isasymlbrace}\isabound{P}{\isasymrbrace}{\isacharcomma}{\kern0pt}{\isasymlbrace}\isabound{{\isasymGamma}}{\isasymrbrace}{\isasymrangle}\ {\isasymlbrace}\isabound{c}{\isasymrbrace}\ {\isasymnoteq}\ {\isadigit{0}}{\isacharparenright}{\kern0pt}\ {\isacharequal}{\kern0pt}\ \isavar{D}\ \isabound{P}\ \isabound{{\isasymGamma}}\ \isabound{c}{\isacharsemicolon}{\kern0pt}\ \isaconst{prf{\isacharunderscore}{\kern0pt}derives{\isachardot}{\kern0pt}valid}\ \isavar{D}\ {\isacharparenleft}{\kern0pt}{\isacharparenleft}{\kern0pt}{\isasymemptyset}{\isacharcomma}{\kern0pt}\ \isavar{c}{\isacharparenright}{\kern0pt}\ {\isacharhash}{\kern0pt}\ \isavar{Q}{\isacharparenright}{\kern0pt}{\isasymrbrakk}\ {\isasymLongrightarrow}\ {\isasymemptyset}\ {\isasymturnstile}\ \isaconst{iChkD}\ \isavar{Dt}\ {\isacharparenleft}{\kern0pt}\isactrlbold n{\isasymlbrace}{\isacharparenleft}{\kern0pt}{\isasymemptyset}{\isacharcomma}{\kern0pt}\ \isavar{c}{\isacharparenright}{\kern0pt}\ {\isacharhash}{\kern0pt}\ \isavar{Q}{\isasymrbrace}{\isacharparenright}{\kern0pt}\ {\isacharparenleft}{\kern0pt}\isactrlbold n{\isasymlbrace}\isavar{c}{\isasymrbrace}{\isacharparenright}{\kern0pt}}%
}%
\SNIP{Hybrids-Paper-Statements:thm:chkG-iChkD-genuine-proves-0}{%
\isakeywordONE{thm}\isamarkupfalse%
\ chkG{\isacharunderscore}{\kern0pt}iChkD{\isacharunderscore}{\kern0pt}genuine{\isacharunderscore}{\kern0pt}proves%
\isanewline%
}%
\SNIP{Hybrids-Paper-Statements:thm:chkG-iChkD-genuine-proves-1}{%
\isa{{\isasymlbrakk}{\isasymAnd}\isabound{P}\ \isabound{{\isasymGamma}}\ \isabound{c}{\isachardot}{\kern0pt}\ {\isacharparenleft}{\kern0pt}\isaconst{pr{\isadigit{2}}fi}\ \isavar{Dt}\ {\isasymlangle}{\isasymlbrace}\isabound{P}{\isasymrbrace}{\isacharcomma}{\kern0pt}{\isasymlbrace}\isabound{{\isasymGamma}}{\isasymrbrace}{\isasymrangle}\ {\isasymlbrace}\isabound{c}{\isasymrbrace}\ {\isasymnoteq}\ {\isadigit{0}}{\isacharparenright}{\kern0pt}\ {\isacharequal}{\kern0pt}\ \isavar{D}\ \isabound{P}\ \isabound{{\isasymGamma}}\ \isabound{c}{\isacharsemicolon}{\kern0pt}\ {\isasymemptyset}\ {\isasymturnstile}\ \isaconst{iChkD}\ \isavar{Dt}\ {\isacharparenleft}{\kern0pt}\isactrlbold n\isavar{p}{\isacharparenright}{\kern0pt}\ {\isacharparenleft}{\kern0pt}\isactrlbold n{\isasymlbrace}\isavar{c}{\isasymrbrace}{\isacharparenright}{\kern0pt}{\isasymrbrakk}\ {\isasymLongrightarrow}\ {\isasymexists}\isabound{P}{\isachardot}{\kern0pt}\ \isavar{p}\ {\isacharequal}{\kern0pt}\ {\isasymlbrace}\isabound{P}{\isasymrbrace}\ {\isasymand}\ \isaconst{prf{\isacharunderscore}{\kern0pt}derives{\isachardot}{\kern0pt}proves}\ \isavar{D}\ \isabound{P}\ {\isasymemptyset}\ \isavar{c}}%
}%
\SNIP{Hybrids-Paper-Statements:thm:closed-val-0}{%
\isakeywordONE{thm}\isamarkupfalse%
\ closed{\isacharunderscore}{\kern0pt}val%
\isanewline%
}%
\SNIP{Hybrids-Paper-Statements:thm:closed-val-1}{%
\isa{{\isasymemptyset}\ {\isasymturnstile}\ \isavar{C}\ \isactrlbold N\ {\isasymLongrightarrow}\ {\isasymexists}\isabound{v}{\isachardot}{\kern0pt}\ {\isasymemptyset}\ {\isasymturnstile}\ \isavar{C}\ \isactrlbold {\isacharequal}{\kern0pt}\ \isactrlbold n\isabound{v}}%
}%
\SNIP{Hybrids-Paper-Statements:thm:cm-codes-N-0}{%
\isakeywordONE{thm}\isamarkupfalse%
\ cm{\isacharunderscore}{\kern0pt}codes{\isacharunderscore}{\kern0pt}N%
\isanewline%
}%
\SNIP{Hybrids-Paper-Statements:thm:cm-codes-N-1}{%
\isa{\isavar{{\isasymGamma}}\ {\isasymturnstile}\ \isaconst{cmSuc}\ \isactrlbold N\isasep\isanewline%
}%
\SNIP{Hybrids-Paper-Statements:thm:cm-codes-N-2}{%
\isavar{{\isasymGamma}}\ {\isasymturnstile}\ \isaconst{cmFSuc}\ \isactrlbold N\isasep\isanewline%
}%
\SNIP{Hybrids-Paper-Statements:thm:cm-codes-N-3}{%
\isavar{{\isasymGamma}}\ {\isasymturnstile}\ \isavar{n}\ \isactrlbold N\ {\isasymLongrightarrow}\ \isavar{{\isasymGamma}}\ {\isasymturnstile}\ \isaconst{cmNum}\ \isavar{n}\ \isactrlbold N\isasep\isanewline%
}%
\SNIP{Hybrids-Paper-Statements:thm:cm-codes-N-4}{%
\isavar{{\isasymGamma}}\ {\isasymturnstile}\ \isavar{a}\ \isactrlbold N\ {\isasymLongrightarrow}\ \isavar{{\isasymGamma}}\ {\isasymturnstile}\ \isaconst{cmFArg}\ \isavar{a}\ \isactrlbold N\isasep\isanewline%
}%
\SNIP{Hybrids-Paper-Statements:thm:cm-codes-N-5}{%
{\isasymlbrakk}\isavar{{\isasymGamma}}\ {\isasymturnstile}\ \isavar{a}\ \isactrlbold N{\isacharsemicolon}{\kern0pt}\ \isavar{{\isasymGamma}}\ {\isasymturnstile}\ \isavar{b}\ \isactrlbold N{\isasymrbrakk}\ {\isasymLongrightarrow}\ \isavar{{\isasymGamma}}\ {\isasymturnstile}\ \isaconst{cmApp}\ \isavar{a}\ \isavar{b}\ \isactrlbold N}%
}%
\SNIP{Hybrids-Paper-Statements:thm:cm-val-fun-0}{%
\isakeywordONE{thm}\isamarkupfalse%
\ cm{\isacharunderscore}{\kern0pt}val{\isacharunderscore}{\kern0pt}fun%
\isanewline%
}%
\SNIP{Hybrids-Paper-Statements:thm:cm-val-fun-1}{%
\isa{{\isasymlbrakk}\isavar{{\isasymGamma}}\ {\isasymturnstile}\ \isavar{c}\ \isactrlbold N{\isacharsemicolon}{\kern0pt}\ \isavar{{\isasymGamma}}\ {\isasymturnstile}\ \isavar{v}\ \isactrlbold N{\isacharsemicolon}{\kern0pt}\ \isavar{{\isasymGamma}}\ {\isasymturnstile}\ \isavar{w}\ \isactrlbold N{\isacharsemicolon}{\kern0pt}\ \isavar{{\isasymGamma}}\ {\isasymturnstile}\ \isaconst{cmVal}\ \isavar{c}\ \isavar{v}{\isacharsemicolon}{\kern0pt}\ \isavar{{\isasymGamma}}\ {\isasymturnstile}\ \isaconst{cmVal}\ \isavar{c}\ \isavar{w}{\isasymrbrakk}\ {\isasymLongrightarrow}\ \isavar{{\isasymGamma}}\ {\isasymturnstile}\ \isavar{v}\ \isactrlbold {\isacharequal}{\kern0pt}\ \isavar{w}}%
}%
\SNIP{Hybrids-Paper-Statements:thm:cz-DR-grd-valid-0}{%
\isakeywordONE{thm}\isamarkupfalse%
\ cz{\isacharunderscore}{\kern0pt}DR{\isacharunderscore}{\kern0pt}grd{\isacharunderscore}{\kern0pt}valid%
\isanewline%
}%
\SNIP{Hybrids-Paper-Statements:thm:cz-DR-grd-valid-1}{%
\isa{{\isasymlbrakk}\isaconst{prf{\isacharunderscore}{\kern0pt}derives{\isachardot}{\kern0pt}valid}\ {\isacharparenleft}{\kern0pt}\isaconst{cz{\isacharunderscore}{\kern0pt}DR}\ \isavar{Rs}{\isacharparenright}{\kern0pt}\ \isavar{Q}{\isacharsemicolon}{\kern0pt}\ \isaconst{cz{\isacharunderscore}{\kern0pt}gprf}\ \isavar{Q}{\isasymrbrakk}\ {\isasymLongrightarrow}\ \isaconst{prf{\isacharunderscore}{\kern0pt}derives{\isachardot}{\kern0pt}valid}\ {\isacharparenleft}{\kern0pt}\isaconst{cz{\isacharunderscore}{\kern0pt}DR}\ {\isacharparenleft}{\kern0pt}\isaconst{map}\ \isaconst{cz{\isacharunderscore}{\kern0pt}grd}\ \isavar{Rs}{\isacharparenright}{\kern0pt}{\isacharparenright}{\kern0pt}\ \isavar{Q}}%
}%
\SNIP{Hybrids-Paper-Statements:thm:cz-acceptS-of-mem-0}{%
\isakeywordONE{thm}\isamarkupfalse%
\ cz{\isacharunderscore}{\kern0pt}acceptS{\isacharunderscore}{\kern0pt}of{\isacharunderscore}{\kern0pt}mem%
\isanewline%
}%
\SNIP{Hybrids-Paper-Statements:thm:cz-acceptS-of-mem-1}{%
\isa{{\isasymlbrakk}\isaconst{crows}\ \isavar{Rd}\ {\isacharparenleft}{\kern0pt}\isaconst{map}\ \isaconst{cz{\isacharunderscore}{\kern0pt}grd}\ \isavar{Rr}{\isacharparenright}{\kern0pt}{\isacharsemicolon}{\kern0pt}\ \isaconst{set}\ \isaconst{cz{\isacharunderscore}{\kern0pt}relFin}\ {\isasymsubseteq}\ \isaconst{set}\ \isavar{Rr}{\isacharsemicolon}{\kern0pt}\ \isaconst{prf{\isacharunderscore}{\kern0pt}derives{\isachardot}{\kern0pt}valid}\ {\isacharparenleft}{\kern0pt}\isaconst{cz{\isacharunderscore}{\kern0pt}DR}\ {\isacharparenleft}{\kern0pt}\isaconst{map}\ \isaconst{cz{\isacharunderscore}{\kern0pt}grd}\ \isavar{Rr}{\isacharparenright}{\kern0pt}{\isacharparenright}{\kern0pt}\ \isavar{Q}{\isacharsemicolon}{\kern0pt}\ \isavar{Q}\ {\isasymC}{\isasymlbrakk}{\isacharbraceleft}{\kern0pt}{\isacharbar}{\kern0pt}{\isacharbar}{\kern0pt}{\isacharbraceright}{\kern0pt}\ {\isasymturnstile}\ \isavar{c}{\isasymrbrakk}{\isacharsemicolon}{\kern0pt}\ \isaconst{cz{\isacharunderscore}{\kern0pt}ngd}\ {\isacharbraceleft}{\kern0pt}{\isacharbar}{\kern0pt}{\isacharbar}{\kern0pt}{\isacharbraceright}{\kern0pt}\ \isavar{c}{\isasymrbrakk}\ {\isasymLongrightarrow}\ {\isasymexists}\isabound{L}{\isachardot}{\kern0pt}\ {\isasymemptyset}\ {\isasymturnstile}\ \isaconst{iChkD}\ {\isacharparenleft}{\kern0pt}\isaconst{drvChkIdxG}\ \isavar{Rd}{\isacharparenright}{\kern0pt}\ {\isacharparenleft}{\kern0pt}\isactrlbold n\isabound{L}{\isacharparenright}{\kern0pt}\ {\isacharparenleft}{\kern0pt}\isactrlbold n{\isasymlbrace}\isavar{c}{\isasymrbrace}{\isacharparenright}{\kern0pt}}%
}%
\SNIP{Hybrids-Paper-Statements:thm:cz-adm-gen-0}{%
\isakeywordONE{thm}\isamarkupfalse%
\ cz{\isacharunderscore}{\kern0pt}adm{\isacharunderscore}{\kern0pt}gen%
\isanewline%
}%
\SNIP{Hybrids-Paper-Statements:thm:cz-adm-gen-1}{%
\isa{{\isasymlbrakk}{\isasymAnd}\isabound{R}\ \isabound{P}\ \isabound{{\isasymGamma}}\ \isabound{c}{\isachardot}{\kern0pt}\ {\isasymlbrakk}\isabound{R}\ {\isasymin}\ \isaconst{set}\ \isavar{Rs}{\isacharsemicolon}{\kern0pt}\ \isabound{R}\ \isabound{P}\ \isabound{{\isasymGamma}}\ \isabound{c}{\isacharsemicolon}{\kern0pt}\ \isavar{Inv}\ \isabound{{\isasymGamma}}\ \isabound{c}{\isacharsemicolon}{\kern0pt}\ \isavar{Fm}\ \isabound{c}{\isacharsemicolon}{\kern0pt}\ {\isasymforall}\isabound{{\isasymDelta}}\ \isabound{d}{\isachardot}{\kern0pt}\ \isabound{P}\ {\isasymC}{\isasymlbrakk}\isabound{{\isasymDelta}}\ {\isasymturnstile}\ \isabound{d}{\isasymrbrakk}\ {\isasymlongrightarrow}\ \isavar{Inv}\ \isabound{{\isasymDelta}}\ \isabound{d}{\isacharsemicolon}{\kern0pt}\ {\isasymforall}\isabound{{\isasymDelta}}\ \isabound{d}{\isachardot}{\kern0pt}\ \isabound{P}\ {\isasymC}{\isasymlbrakk}\isabound{{\isasymDelta}}\ {\isasymturnstile}\ \isabound{d}{\isasymrbrakk}\ {\isasymlongrightarrow}\ \isavar{Fm}\ \isabound{d}\ {\isasymlongrightarrow}\ \isavar{Thm}\ \isabound{{\isasymDelta}}\ \isabound{d}{\isasymrbrakk}\ {\isasymLongrightarrow}\ \isavar{Thm}\ \isabound{{\isasymGamma}}\ \isabound{c}{\isacharsemicolon}{\kern0pt}\ \isaconst{prf{\isacharunderscore}{\kern0pt}derives{\isachardot}{\kern0pt}valid}\ {\isacharparenleft}{\kern0pt}\isaconst{cz{\isacharunderscore}{\kern0pt}DR}\ {\isacharparenleft}{\kern0pt}\isaconst{map}\ {\isacharparenleft}{\kern0pt}{\isasymlambda}\isabound{R}\ \isabound{P}\ \isabound{{\isasymGamma}}\ \isabound{c}{\isachardot}{\kern0pt}\ \isabound{R}\ \isabound{P}\ \isabound{{\isasymGamma}}\ \isabound{c}\ {\isasymand}\ \isavar{Inv}\ \isabound{{\isasymGamma}}\ \isabound{c}{\isacharparenright}{\kern0pt}\ \isavar{Rs}{\isacharparenright}{\kern0pt}{\isacharparenright}{\kern0pt}\ \isavar{P}{\isasymrbrakk}\ {\isasymLongrightarrow}\ {\isacharparenleft}{\kern0pt}{\isasymforall}\isabound{{\isasymDelta}}\ \isabound{d}{\isachardot}{\kern0pt}\ \isavar{P}\ {\isasymC}{\isasymlbrakk}\isabound{{\isasymDelta}}\ {\isasymturnstile}\ \isabound{d}{\isasymrbrakk}\ {\isasymlongrightarrow}\ \isavar{Inv}\ \isabound{{\isasymDelta}}\ \isabound{d}{\isacharparenright}{\kern0pt}\ {\isasymand}\ {\isacharparenleft}{\kern0pt}{\isasymforall}\isabound{{\isasymDelta}}\ \isabound{d}{\isachardot}{\kern0pt}\ \isavar{P}\ {\isasymC}{\isasymlbrakk}\isabound{{\isasymDelta}}\ {\isasymturnstile}\ \isabound{d}{\isasymrbrakk}\ {\isasymlongrightarrow}\ \isavar{Fm}\ \isabound{d}\ {\isasymlongrightarrow}\ \isavar{Thm}\ \isabound{{\isasymDelta}}\ \isabound{d}{\isacharparenright}{\kern0pt}}%
}%
\SNIP{Hybrids-Paper-Statements:thm:cz-adm-rlxW-0}{%
\isakeywordONE{thm}\isamarkupfalse%
\ cz{\isacharunderscore}{\kern0pt}adm{\isacharunderscore}{\kern0pt}rlxW%
\isanewline%
}%
\SNIP{Hybrids-Paper-Statements:thm:cz-adm-rlxW-1}{%
\isa{{\isasymforall}\isabound{R}{\isasymin}\isaconst{set}\ {\isacharparenleft}{\kern0pt}\isaconst{cz{\isacharunderscore}{\kern0pt}rlxW}\ \isavar{wac}{\isacharparenright}{\kern0pt}{\isachardot}{\kern0pt}\ \isaconst{cz{\isacharunderscore}{\kern0pt}admR}\ {\isacharparenleft}{\kern0pt}{\isasymlambda}{\isacharunderscore}{\kern0pt}{\isachardot}{\kern0pt}\ \isaconst{True}{\isacharparenright}{\kern0pt}\ \isavar{wac}\ \isabound{R}}%
}%
\SNIP{Hybrids-Paper-Statements:thm:cz-allE-reads-idx-0}{%
\isakeywordONE{thm}\isamarkupfalse%
\ cz{\isacharunderscore}{\kern0pt}allE{\isacharunderscore}{\kern0pt}reads{\isacharunderscore}{\kern0pt}idx%
\isanewline%
}%
\SNIP{Hybrids-Paper-Statements:thm:cz-allE-reads-idx-1}{%
\isa{\isaconst{cz{\isacharunderscore}{\kern0pt}allE{\isacharunderscore}{\kern0pt}reads}\ \isaconst{cz{\isacharunderscore}{\kern0pt}allEIdx}}%
}%
\SNIP{Hybrids-Paper-Statements:thm:cz-allI-reads-idx-0}{%
\isakeywordONE{thm}\isamarkupfalse%
\ cz{\isacharunderscore}{\kern0pt}allI{\isacharunderscore}{\kern0pt}reads{\isacharunderscore}{\kern0pt}idx%
\isanewline%
}%
\SNIP{Hybrids-Paper-Statements:thm:cz-allI-reads-idx-1}{%
\isa{\isaconst{cz{\isacharunderscore}{\kern0pt}allI{\isacharunderscore}{\kern0pt}reads}\ \isaconst{cz{\isacharunderscore}{\kern0pt}allIIdx}}%
}%
\SNIP{Hybrids-Paper-Statements:thm:cz-axC-fires-0}{%
\isakeywordONE{thm}\isamarkupfalse%
\ cz{\isacharunderscore}{\kern0pt}axC{\isacharunderscore}{\kern0pt}fires%
\isanewline%
}%
\SNIP{Hybrids-Paper-Statements:thm:cz-axC-fires-1}{%
\isa{\isaconst{cz{\isacharunderscore}{\kern0pt}rel{\isacharunderscore}{\kern0pt}axC}\ \isavar{{\isasymphi}}\ \isavar{P}\ \isavar{{\isasymGamma}}\ \isavar{c}\ {\isasymLongrightarrow}\ \isaconst{pr{\isadigit{2}}fi}\ {\isacharparenleft}{\kern0pt}\isaconst{cz{\isacharunderscore}{\kern0pt}axIdx}\ \isavar{{\isasymphi}}{\isacharparenright}{\kern0pt}\ {\isasymlangle}{\isasymlbrace}\isavar{P}{\isasymrbrace}{\isacharcomma}{\kern0pt}{\isasymlbrace}\isavar{{\isasymGamma}}{\isasymrbrace}{\isasymrangle}\ {\isasymlbrace}\isavar{c}{\isasymrbrace}\ {\isasymnoteq}\ {\isadigit{0}}}%
}%
\SNIP{Hybrids-Paper-Statements:thm:cz-ax-read-0}{%
\isakeywordONE{thm}\isamarkupfalse%
\ cz{\isacharunderscore}{\kern0pt}ax{\isacharunderscore}{\kern0pt}read%
\isanewline%
}%
\SNIP{Hybrids-Paper-Statements:thm:cz-ax-read-1}{%
\isa{{\isasymlbrakk}\isavar{{\isasymGamma}}\ {\isasymturnstile}\ \isavar{k}\ \isactrlbold N{\isacharsemicolon}{\kern0pt}\ \isavar{{\isasymGamma}}\ {\isasymturnstile}\ \isaconst{cmp}\ {\isacharparenleft}{\kern0pt}\isaconst{cz{\isacharunderscore}{\kern0pt}axIdx}\ \isavar{{\isasymphi}}{\isacharparenright}{\kern0pt}\ \isactrlbold {\isasymcdot}\ \isaconst{cpPair}\ {\isacharparenleft}{\kern0pt}\isaconst{cpSnd}\ \isavar{k}{\isacharparenright}{\kern0pt}\ {\isacharparenleft}{\kern0pt}\isaconst{cpFst}\ {\isacharparenleft}{\kern0pt}\isaconst{cpFst}\ \isavar{k}{\isacharparenright}{\kern0pt}{\isacharparenright}{\kern0pt}\ \isactrlbold {\isasymcdot}\ \isaconst{cpSnd}\ {\isacharparenleft}{\kern0pt}\isaconst{cpFst}\ \isavar{k}{\isacharparenright}{\kern0pt}\ \isactrlbold {\isasymnoteq}\ \isactrlbold {\isadigit{0}}{\isasymrbrakk}\ {\isasymLongrightarrow}\ \isavar{{\isasymGamma}}\ {\isasymturnstile}\ \isaconst{cpSnd}\ {\isacharparenleft}{\kern0pt}\isaconst{cpFst}\ \isavar{k}{\isacharparenright}{\kern0pt}\ \isactrlbold {\isacharequal}{\kern0pt}\ \isactrlbold n{\isasymlbrace}\isavar{{\isasymphi}}{\isasymrbrace}}%
}%
\SNIP{Hybrids-Paper-Statements:thm:cz-badE-num-0}{%
\isakeywordONE{thm}\isamarkupfalse%
\ cz{\isacharunderscore}{\kern0pt}badE{\isacharunderscore}{\kern0pt}num%
\isanewline%
}%
\SNIP{Hybrids-Paper-Statements:thm:cz-badE-num-1}{%
\isa{{\isasymemptyset}\ {\isasymturnstile}\ \isaconst{cz{\isacharunderscore}{\kern0pt}badE}\ \isactrlbold {\isacharequal}{\kern0pt}\ \isactrlbold n{\isasymlbrace}\isactrlbold {\isasymnot}\isactrlbold v\isactrlsub {\isadigit{0}}\ \isactrlbold {\isacharequal}{\kern0pt}\ \isactrlbold v\isactrlsub {\isadigit{0}}{\isasymrbrace}}%
}%
\SNIP{Hybrids-Paper-Statements:thm:cz-compl-genG-0}{%
\isakeywordONE{thm}\isamarkupfalse%
\ cz{\isacharunderscore}{\kern0pt}compl{\isacharunderscore}{\kern0pt}genG%
\isanewline%
}%
\SNIP{Hybrids-Paper-Statements:thm:cz-compl-genG-1}{%
\isa{{\isasymlbrakk}\isaconst{set}\ \isaconst{cz{\isacharunderscore}{\kern0pt}relFin}\ {\isasymsubseteq}\ \isaconst{set}\ \isavar{Rs}{\isacharsemicolon}{\kern0pt}\ \isavar{Ax}\ {\isacharparenleft}{\kern0pt}\isaconst{zf{\isacharunderscore}{\kern0pt}syntax{\isachardot}{\kern0pt}zf{\isacharunderscore}{\kern0pt}inf}\ {\isasymlbrace}\isaconst{roNot}{\isasymrbrace}\ {\isasymlbrace}\isaconst{roOr}{\isasymrbrace}\ {\isasymlbrace}\isaconst{roEq}{\isasymrbrace}\ {\isadigit{1}}{\isadigit{0}}\ {\isadigit{1}}{\isadigit{1}}{\isacharparenright}{\kern0pt}\ {\isasymLongrightarrow}\ \isaconst{cz{\isacharunderscore}{\kern0pt}rel{\isacharunderscore}{\kern0pt}axC}\ {\isacharparenleft}{\kern0pt}\isaconst{zf{\isacharunderscore}{\kern0pt}syntax{\isachardot}{\kern0pt}zf{\isacharunderscore}{\kern0pt}inf}\ {\isasymlbrace}\isaconst{roNot}{\isasymrbrace}\ {\isasymlbrace}\isaconst{roOr}{\isasymrbrace}\ {\isasymlbrace}\isaconst{roEq}{\isasymrbrace}\ {\isadigit{1}}{\isadigit{0}}\ {\isadigit{1}}{\isadigit{1}}{\isacharparenright}{\kern0pt}\ {\isasymin}\ \isaconst{set}\ \isavar{Rs}{\isacharsemicolon}{\kern0pt}\ \isavar{wac}\ {\isasymLongrightarrow}\ \isaconst{cz{\isacharunderscore}{\kern0pt}rel{\isacharunderscore}{\kern0pt}axC}\ {\isacharparenleft}{\kern0pt}\isaconst{zf{\isacharunderscore}{\kern0pt}syntax{\isachardot}{\kern0pt}zf{\isacharunderscore}{\kern0pt}ac}\ {\isasymlbrace}\isaconst{roNot}{\isasymrbrace}\ {\isasymlbrace}\isaconst{roOr}{\isasymrbrace}\ {\isasymlbrace}\isaconst{roEq}{\isasymrbrace}\ {\isadigit{1}}{\isadigit{0}}\ {\isadigit{1}}{\isadigit{1}}{\isacharparenright}{\kern0pt}\ {\isasymin}\ \isaconst{set}\ \isavar{Rs}{\isacharsemicolon}{\kern0pt}\ \isaconst{prf{\isacharunderscore}{\kern0pt}derives{\isachardot}{\kern0pt}valid}\ {\isacharparenleft}{\kern0pt}\isaconst{gz{\isacharunderscore}{\kern0pt}zder}\ \isavar{Dn}\ \isavar{Ax}\ \isavar{wac}{\isacharparenright}{\kern0pt}\ \isavar{P}{\isacharsemicolon}{\kern0pt}\ \isaconst{zf{\isacharunderscore}{\kern0pt}syntax{\isachardot}{\kern0pt}zz{\isacharunderscore}{\kern0pt}zwf{\isacharunderscore}{\kern0pt}prf}\ {\isasymlbrace}\isaconst{roNot}{\isasymrbrace}\ {\isasymlbrace}\isaconst{roOr}{\isasymrbrace}\ {\isasymlbrace}\isaconst{roEq}{\isasymrbrace}\ {\isadigit{1}}{\isadigit{0}}\ {\isadigit{1}}{\isadigit{1}}\ \isavar{P}{\isasymrbrakk}\ {\isasymLongrightarrow}\ {\isasymexists}\isabound{Q}{\isachardot}{\kern0pt}\ \isaconst{prf{\isacharunderscore}{\kern0pt}derives{\isachardot}{\kern0pt}valid}\ {\isacharparenleft}{\kern0pt}\isaconst{cz{\isacharunderscore}{\kern0pt}DR}\ \isavar{Rs}{\isacharparenright}{\kern0pt}\ \isabound{Q}\ {\isasymand}\ \isaconst{cz{\isacharunderscore}{\kern0pt}gprf}\ \isabound{Q}\ {\isasymand}\ \isaconst{set}\ \isavar{P}\ {\isasymsubseteq}\ \isaconst{set}\ \isabound{Q}}%
}%
\SNIP{Hybrids-Paper-Statements:thm:cz-compl-relS-0}{%
\isakeywordONE{thm}\isamarkupfalse%
\ cz{\isacharunderscore}{\kern0pt}compl{\isacharunderscore}{\kern0pt}relS%
\isanewline%
}%
\SNIP{Hybrids-Paper-Statements:thm:cz-compl-relS-1}{%
\isa{{\isasymlbrakk}\isaconst{prf{\isacharunderscore}{\kern0pt}derives{\isachardot}{\kern0pt}valid}\ {\isacharparenleft}{\kern0pt}\isaconst{zf{\isacharunderscore}{\kern0pt}syntax{\isachardot}{\kern0pt}derives}\ {\isasymlbrace}\isaconst{roNot}{\isasymrbrace}\ {\isasymlbrace}\isaconst{roOr}{\isasymrbrace}\ {\isasymlbrace}\isaconst{roEq}{\isasymrbrace}\ {\isadigit{1}}{\isadigit{0}}\ {\isadigit{1}}{\isadigit{1}}\ \isavar{wac}{\isacharparenright}{\kern0pt}\ \isavar{P}{\isacharsemicolon}{\kern0pt}\ \isaconst{zf{\isacharunderscore}{\kern0pt}syntax{\isachardot}{\kern0pt}zz{\isacharunderscore}{\kern0pt}zwf{\isacharunderscore}{\kern0pt}prf}\ {\isasymlbrace}\isaconst{roNot}{\isasymrbrace}\ {\isasymlbrace}\isaconst{roOr}{\isasymrbrace}\ {\isasymlbrace}\isaconst{roEq}{\isasymrbrace}\ {\isadigit{1}}{\isadigit{0}}\ {\isadigit{1}}{\isadigit{1}}\ \isavar{P}{\isacharsemicolon}{\kern0pt}\ \isavar{P}\ {\isasymC}{\isasymlbrakk}\isavar{{\isasymGamma}}\ {\isasymturnstile}\ \isavar{c}{\isasymrbrakk}{\isasymrbrakk}\ {\isasymLongrightarrow}\ {\isasymexists}\isabound{Q}{\isachardot}{\kern0pt}\ \isaconst{prf{\isacharunderscore}{\kern0pt}derives{\isachardot}{\kern0pt}valid}\ {\isacharparenleft}{\kern0pt}\isaconst{cz{\isacharunderscore}{\kern0pt}DR}\ {\isacharparenleft}{\kern0pt}\isaconst{cz{\isacharunderscore}{\kern0pt}relS}\ \isavar{wac}{\isacharparenright}{\kern0pt}{\isacharparenright}{\kern0pt}\ \isabound{Q}\ {\isasymand}\ \isabound{Q}\ {\isasymC}{\isasymlbrakk}\isavar{{\isasymGamma}}\ {\isasymturnstile}\ \isavar{c}{\isasymrbrakk}}%
}%
\SNIP{Hybrids-Paper-Statements:thm:cz-compl-stepG-0}{%
\isakeywordONE{thm}\isamarkupfalse%
\ cz{\isacharunderscore}{\kern0pt}compl{\isacharunderscore}{\kern0pt}stepG%
\isanewline%
}%
\SNIP{Hybrids-Paper-Statements:thm:cz-compl-stepG-1}{%
\isa{{\isasymlbrakk}\isaconst{set}\ \isaconst{cz{\isacharunderscore}{\kern0pt}relFin}\ {\isasymsubseteq}\ \isaconst{set}\ \isavar{Rs}{\isacharsemicolon}{\kern0pt}\ \isavar{Ax}\ {\isacharparenleft}{\kern0pt}\isaconst{zf{\isacharunderscore}{\kern0pt}syntax{\isachardot}{\kern0pt}zf{\isacharunderscore}{\kern0pt}inf}\ {\isasymlbrace}\isaconst{roNot}{\isasymrbrace}\ {\isasymlbrace}\isaconst{roOr}{\isasymrbrace}\ {\isasymlbrace}\isaconst{roEq}{\isasymrbrace}\ {\isadigit{1}}{\isadigit{0}}\ {\isadigit{1}}{\isadigit{1}}{\isacharparenright}{\kern0pt}\ {\isasymLongrightarrow}\ \isaconst{cz{\isacharunderscore}{\kern0pt}rel{\isacharunderscore}{\kern0pt}axC}\ {\isacharparenleft}{\kern0pt}\isaconst{zf{\isacharunderscore}{\kern0pt}syntax{\isachardot}{\kern0pt}zf{\isacharunderscore}{\kern0pt}inf}\ {\isasymlbrace}\isaconst{roNot}{\isasymrbrace}\ {\isasymlbrace}\isaconst{roOr}{\isasymrbrace}\ {\isasymlbrace}\isaconst{roEq}{\isasymrbrace}\ {\isadigit{1}}{\isadigit{0}}\ {\isadigit{1}}{\isadigit{1}}{\isacharparenright}{\kern0pt}\ {\isasymin}\ \isaconst{set}\ \isavar{Rs}{\isacharsemicolon}{\kern0pt}\ \isavar{wac}\ {\isasymLongrightarrow}\ \isaconst{cz{\isacharunderscore}{\kern0pt}rel{\isacharunderscore}{\kern0pt}axC}\ {\isacharparenleft}{\kern0pt}\isaconst{zf{\isacharunderscore}{\kern0pt}syntax{\isachardot}{\kern0pt}zf{\isacharunderscore}{\kern0pt}ac}\ {\isasymlbrace}\isaconst{roNot}{\isasymrbrace}\ {\isasymlbrace}\isaconst{roOr}{\isasymrbrace}\ {\isasymlbrace}\isaconst{roEq}{\isasymrbrace}\ {\isadigit{1}}{\isadigit{0}}\ {\isadigit{1}}{\isadigit{1}}{\isacharparenright}{\kern0pt}\ {\isasymin}\ \isaconst{set}\ \isavar{Rs}{\isacharsemicolon}{\kern0pt}\ \isaconst{gz{\isacharunderscore}{\kern0pt}zder}\ \isavar{Dn}\ \isavar{Ax}\ \isavar{wac}\ \isavar{P}\ \isavar{{\isasymGamma}}\ \isavar{c}{\isacharsemicolon}{\kern0pt}\ \isaconst{zf{\isacharunderscore}{\kern0pt}syntax{\isachardot}{\kern0pt}zz{\isacharunderscore}{\kern0pt}zwf{\isacharunderscore}{\kern0pt}prf}\ {\isasymlbrace}\isaconst{roNot}{\isasymrbrace}\ {\isasymlbrace}\isaconst{roOr}{\isasymrbrace}\ {\isasymlbrace}\isaconst{roEq}{\isasymrbrace}\ {\isadigit{1}}{\isadigit{0}}\ {\isadigit{1}}{\isadigit{1}}\ {\isacharparenleft}{\kern0pt}{\isacharparenleft}{\kern0pt}\isavar{{\isasymGamma}}{\isacharcomma}{\kern0pt}\ \isavar{c}{\isacharparenright}{\kern0pt}\ {\isacharhash}{\kern0pt}\ \isavar{P}{\isacharparenright}{\kern0pt}{\isacharsemicolon}{\kern0pt}\ \isaconst{prf{\isacharunderscore}{\kern0pt}derives{\isachardot}{\kern0pt}valid}\ {\isacharparenleft}{\kern0pt}\isaconst{cz{\isacharunderscore}{\kern0pt}DR}\ \isavar{Rs}{\isacharparenright}{\kern0pt}\ \isavar{Q}{\isacharsemicolon}{\kern0pt}\ \isaconst{cz{\isacharunderscore}{\kern0pt}gprf}\ \isavar{Q}{\isacharsemicolon}{\kern0pt}\ \isaconst{set}\ \isavar{P}\ {\isasymsubseteq}\ \isaconst{set}\ \isavar{Q}{\isasymrbrakk}\ {\isasymLongrightarrow}\ {\isasymexists}\isabound{Q{\isacharprime}{\kern0pt}}{\isachardot}{\kern0pt}\ \isaconst{prf{\isacharunderscore}{\kern0pt}derives{\isachardot}{\kern0pt}valid}\ {\isacharparenleft}{\kern0pt}\isaconst{cz{\isacharunderscore}{\kern0pt}DR}\ \isavar{Rs}{\isacharparenright}{\kern0pt}\ \isabound{Q{\isacharprime}{\kern0pt}}\ {\isasymand}\ \isaconst{cz{\isacharunderscore}{\kern0pt}gprf}\ \isabound{Q{\isacharprime}{\kern0pt}}\ {\isasymand}\ \isaconst{set}\ \isavar{Q}\ {\isasymsubseteq}\ \isaconst{set}\ \isabound{Q{\isacharprime}{\kern0pt}}\ {\isasymand}\ \isabound{Q{\isacharprime}{\kern0pt}}\ {\isasymC}{\isasymlbrakk}\isavar{{\isasymGamma}}\ {\isasymturnstile}\ \isavar{c}{\isasymrbrakk}}%
}%
\SNIP{Hybrids-Paper-Statements:thm:cz-hyp-read-0}{%
\isakeywordONE{thm}\isamarkupfalse%
\ cz{\isacharunderscore}{\kern0pt}hyp{\isacharunderscore}{\kern0pt}read%
\isanewline%
}%
\SNIP{Hybrids-Paper-Statements:thm:cz-hyp-read-1}{%
\isa{{\isasymlbrakk}\isavar{{\isasymGamma}}\ {\isasymturnstile}\ \isavar{k}\ \isactrlbold N{\isacharsemicolon}{\kern0pt}\ \isavar{{\isasymGamma}}\ {\isasymturnstile}\ \isaconst{cmp}\ \isaconst{cz{\isacharunderscore}{\kern0pt}hypIdx}\ \isactrlbold {\isasymcdot}\ \isaconst{cpPair}\ {\isacharparenleft}{\kern0pt}\isaconst{cpSnd}\ \isavar{k}{\isacharparenright}{\kern0pt}\ {\isacharparenleft}{\kern0pt}\isaconst{cpFst}\ {\isacharparenleft}{\kern0pt}\isaconst{cpFst}\ \isavar{k}{\isacharparenright}{\kern0pt}{\isacharparenright}{\kern0pt}\ \isactrlbold {\isasymcdot}\ \isaconst{cpSnd}\ {\isacharparenleft}{\kern0pt}\isaconst{cpFst}\ \isavar{k}{\isacharparenright}{\kern0pt}\ \isactrlbold {\isasymnoteq}\ \isactrlbold {\isadigit{0}}{\isasymrbrakk}\ {\isasymLongrightarrow}\ \isavar{{\isasymGamma}}\ {\isasymturnstile}\ \isaconst{cmp}\ \isaconst{insetHdIdx}\ \isactrlbold {\isasymcdot}\ \isaconst{cpPair}\ {\isacharparenleft}{\kern0pt}\isactrlbold S\ \isaconst{cpSnd}\ {\isacharparenleft}{\kern0pt}\isaconst{cpFst}\ \isavar{k}{\isacharparenright}{\kern0pt}{\isacharparenright}{\kern0pt}\ {\isacharparenleft}{\kern0pt}\isaconst{cpFst}\ {\isacharparenleft}{\kern0pt}\isaconst{cpFst}\ \isavar{k}{\isacharparenright}{\kern0pt}{\isacharparenright}{\kern0pt}\ \isactrlbold {\isasymcdot}\ {\isacharparenleft}{\kern0pt}\isaconst{cmp}\ \isaconst{length{\isacharunderscore}{\kern0pt}encIdx}\ \isactrlbold {\isasymcdot}\ \isaconst{cpFst}\ {\isacharparenleft}{\kern0pt}\isaconst{cpFst}\ \isavar{k}{\isacharparenright}{\kern0pt}\ \isactrlbold {\isasymcdot}\ \isaconst{cpFst}\ {\isacharparenleft}{\kern0pt}\isaconst{cpFst}\ \isavar{k}{\isacharparenright}{\kern0pt}{\isacharparenright}{\kern0pt}\ \isactrlbold {\isasymnoteq}\ \isactrlbold {\isadigit{0}}}%
}%
\SNIP{Hybrids-Paper-Statements:thm:cz-mem-pos-0}{%
\isakeywordONE{thm}\isamarkupfalse%
\ cz{\isacharunderscore}{\kern0pt}mem{\isacharunderscore}{\kern0pt}pos%
\isanewline%
}%
\SNIP{Hybrids-Paper-Statements:thm:cz-mem-pos-1}{%
\isa{{\isasymlbrakk}\isavar{{\isasymGamma}}\ {\isasymturnstile}\ \isavar{H}\ \isactrlbold N{\isacharsemicolon}{\kern0pt}\ \isavar{{\isasymGamma}}\ {\isasymturnstile}\ \isavar{y}\ \isactrlbold N{\isacharsemicolon}{\kern0pt}\ \isavar{{\isasymGamma}}\ {\isasymturnstile}\ \isaconst{cmp}\ \isaconst{insetHdIdx}\ \isactrlbold {\isasymcdot}\ \isaconst{cpPair}\ {\isacharparenleft}{\kern0pt}\isactrlbold S\ \isavar{y}{\isacharparenright}{\kern0pt}\ \isavar{H}\ \isactrlbold {\isasymcdot}\ {\isacharparenleft}{\kern0pt}\isaconst{cmp}\ \isaconst{length{\isacharunderscore}{\kern0pt}encIdx}\ \isactrlbold {\isasymcdot}\ \isavar{H}\ \isactrlbold {\isasymcdot}\ \isavar{H}{\isacharparenright}{\kern0pt}\ \isactrlbold {\isasymnoteq}\ \isactrlbold {\isadigit{0}}{\isasymrbrakk}\ {\isasymLongrightarrow}\ \isavar{{\isasymGamma}}\ {\isasymturnstile}\ \isactrlbold {\isasymnot}\isaconst{gfold{\isacharunderscore}{\kern0pt}ball}\ {\isacharparenleft}{\kern0pt}\isaconst{cmp}\ \isaconst{length{\isacharunderscore}{\kern0pt}encIdx}\ \isactrlbold {\isasymcdot}\ \isavar{H}\ \isactrlbold {\isasymcdot}\ \isavar{H}{\isacharparenright}{\kern0pt}\ {\isacharparenleft}{\kern0pt}\isactrlbold {\isasymnot}\isaconst{lstIdx}\ {\isacharparenleft}{\kern0pt}{\isasymupharpoonleft}\isavar{H}{\isacharparenright}{\kern0pt}\ \isactrlbold v\isactrlsub {\isadigit{0}}\ \isactrlbold {\isacharequal}{\kern0pt}\ {\isasymupharpoonleft}\isavar{y}{\isacharparenright}{\kern0pt}}%
}%
\SNIP{Hybrids-Paper-Statements:thm:cz-ngIdx-iff-0}{%
\isakeywordONE{thm}\isamarkupfalse%
\ cz{\isacharunderscore}{\kern0pt}ngIdx{\isacharunderscore}{\kern0pt}iff%
\isanewline%
}%
\SNIP{Hybrids-Paper-Statements:thm:cz-ngIdx-iff-1}{%
\isa{{\isacharparenleft}{\kern0pt}\isaconst{pr{\isadigit{2}}fi}\ \isaconst{cz{\isacharunderscore}{\kern0pt}ngIdx}\ {\isasymlangle}{\isasymlbrace}\isavar{P}{\isasymrbrace}{\isacharcomma}{\kern0pt}{\isasymlbrace}\isavar{{\isasymGamma}}{\isasymrbrace}{\isasymrangle}\ {\isasymlbrace}\isavar{c}{\isasymrbrace}\ {\isasymnoteq}\ {\isadigit{0}}{\isacharparenright}{\kern0pt}\ {\isacharequal}{\kern0pt}\ \isaconst{cz{\isacharunderscore}{\kern0pt}ngd}\ \isavar{{\isasymGamma}}\ \isavar{c}}%
}%
\SNIP{Hybrids-Paper-Statements:thm:cz-payload-inert-0}{%
\isakeywordONE{thm}\isamarkupfalse%
\ cz{\isacharunderscore}{\kern0pt}payload{\isacharunderscore}{\kern0pt}inert%
\isanewline%
}%
\SNIP{Hybrids-Paper-Statements:thm:cz-payload-inert-1}{%
\isa{{\isasymlbrakk}\isaconst{cz{\isacharunderscore}{\kern0pt}gprf}\ \isavar{P}{\isacharsemicolon}{\kern0pt}\ \isavar{P}\ {\isasymC}{\isasymlbrakk}\isavar{{\isasymDelta}}\ {\isasymturnstile}\ \isavar{d}{\isasymrbrakk}{\isacharsemicolon}{\kern0pt}\ {\isasymnot}\ \isaconst{zf{\isacharunderscore}{\kern0pt}syntax{\isachardot}{\kern0pt}zz{\isacharunderscore}{\kern0pt}zwf}\ {\isasymlbrace}\isaconst{roNot}{\isasymrbrace}\ {\isasymlbrace}\isaconst{roOr}{\isasymrbrace}\ {\isasymlbrace}\isaconst{roEq}{\isasymrbrace}\ {\isadigit{1}}{\isadigit{0}}\ {\isadigit{1}}{\isadigit{1}}\ \isavar{d}{\isasymrbrakk}\ {\isasymLongrightarrow}\ {\isasymexists}\isabound{w}{\isachardot}{\kern0pt}\ \isavar{d}\ {\isacharequal}{\kern0pt}\ \isaconst{trmVar}\ \isabound{w}\ \isactrlbold {\isasymor}\ \isactrlbold {\isasymnot}\isaconst{trmVar}\ \isabound{w}}%
}%
\SNIP{Hybrids-Paper-Statements:thm:cz-rd-axC-0}{%
\isakeywordONE{thm}\isamarkupfalse%
\ cz{\isacharunderscore}{\kern0pt}rd{\isacharunderscore}{\kern0pt}axC%
\isanewline%
}%
\SNIP{Hybrids-Paper-Statements:thm:cz-rd-axC-1}{%
\isa{\isaconst{cz{\isacharunderscore}{\kern0pt}rdOK}\ {\isacharparenleft}{\kern0pt}\isaconst{cz{\isacharunderscore}{\kern0pt}axIdx}\ \isavar{{\isasymphi}}{\isacharparenright}{\kern0pt}\ {\isacharparenleft}{\kern0pt}\isaconst{cz{\isacharunderscore}{\kern0pt}rel{\isacharunderscore}{\kern0pt}axC}\ \isavar{{\isasymphi}}{\isacharparenright}{\kern0pt}}%
}%
\SNIP{Hybrids-Paper-Statements:thm:cz-relS-adm-0}{%
\isakeywordONE{thm}\isamarkupfalse%
\ cz{\isacharunderscore}{\kern0pt}relS{\isacharunderscore}{\kern0pt}adm%
\isanewline%
}%
\SNIP{Hybrids-Paper-Statements:thm:cz-relS-adm-1}{%
\isa{{\isasymlbrakk}\isaconst{prf{\isacharunderscore}{\kern0pt}derives{\isachardot}{\kern0pt}valid}\ {\isacharparenleft}{\kern0pt}\isaconst{cz{\isacharunderscore}{\kern0pt}DR}\ {\isacharparenleft}{\kern0pt}\isaconst{cz{\isacharunderscore}{\kern0pt}relS{\isacharprime}{\kern0pt}}\ \isavar{wac}{\isacharparenright}{\kern0pt}{\isacharparenright}{\kern0pt}\ \isavar{P}{\isacharsemicolon}{\kern0pt}\ \isavar{P}\ {\isasymC}{\isasymlbrakk}\isavar{{\isasymGamma}}\ {\isasymturnstile}\ \isavar{c}{\isasymrbrakk}{\isacharsemicolon}{\kern0pt}\ \isaconst{zf{\isacharunderscore}{\kern0pt}syntax{\isachardot}{\kern0pt}zz{\isacharunderscore}{\kern0pt}zwf}\ {\isasymlbrace}\isaconst{roNot}{\isasymrbrace}\ {\isasymlbrace}\isaconst{roOr}{\isasymrbrace}\ {\isasymlbrace}\isaconst{roEq}{\isasymrbrace}\ {\isadigit{1}}{\isadigit{0}}\ {\isadigit{1}}{\isadigit{1}}\ \isavar{c}{\isasymrbrakk}\ {\isasymLongrightarrow}\ \isaconst{gzthm}\ \isavar{wac}\ \isavar{{\isasymGamma}}\ \isavar{c}}%
}%
\SNIP{Hybrids-Paper-Statements:thm:cz-strict-crows-exact-0}{%
\isakeywordONE{thm}\isamarkupfalse%
\ cz{\isacharunderscore}{\kern0pt}strict{\isacharunderscore}{\kern0pt}crows{\isacharunderscore}{\kern0pt}exact%
\isanewline%
}%
\SNIP{Hybrids-Paper-Statements:thm:cz-strict-crows-exact-1}{%
\isa{\isaconst{list{\isacharunderscore}{\kern0pt}all{\isadigit{2}}}\ \isaconst{cz{\isacharunderscore}{\kern0pt}rdOK}\ \isavar{Xs}\ \isavar{Rs}\ {\isasymLongrightarrow}\ \isaconst{crows{\isacharunderscore}{\kern0pt}exact}\ {\isacharparenleft}{\kern0pt}\isaconst{map}\ \isaconst{cz{\isacharunderscore}{\kern0pt}sgIdx}\ \isavar{Xs}{\isacharparenright}{\kern0pt}\ {\isacharparenleft}{\kern0pt}\isaconst{map}\ \isaconst{cz{\isacharunderscore}{\kern0pt}grd}\ \isavar{Rs}{\isacharparenright}{\kern0pt}\ \isaconst{cz{\isacharunderscore}{\kern0pt}ngd}}%
}%
\SNIP{Hybrids-Paper-Statements:thm:cz-tblFinCS-true-iff-0}{%
\isakeywordONE{thm}\isamarkupfalse%
\ cz{\isacharunderscore}{\kern0pt}tblFinCS{\isacharunderscore}{\kern0pt}true{\isacharunderscore}{\kern0pt}iff%
\isanewline%
}%
\SNIP{Hybrids-Paper-Statements:thm:cz-tblFinCS-true-iff-1}{%
\isa{\isaconst{omv}\ {\isacharparenleft}{\kern0pt}\isaconst{ConOf}\ {\isacharparenleft}{\kern0pt}\isaconst{iChkD}\ {\isacharparenleft}{\kern0pt}\isaconst{drvChkIdxG}\ \isaconst{cz{\isacharunderscore}{\kern0pt}tblFinCS}{\isacharparenright}{\kern0pt}{\isacharparenright}{\kern0pt}\ \isaconst{cz{\isacharunderscore}{\kern0pt}badE}{\isacharparenright}{\kern0pt}\ {\isasymlbrace}\isaconst{True}{\isasymrbrace}\ {\isacharequal}{\kern0pt}\ {\isacharparenleft}{\kern0pt}{\isasymnot}\ \isaconst{gzthmA}\ {\isacharparenleft}{\kern0pt}{\isasymlambda}\isabound{c}{\isachardot}{\kern0pt}\ \isabound{c}\ {\isasymnoteq}\ \isaconst{zf{\isacharunderscore}{\kern0pt}syntax{\isachardot}{\kern0pt}zf{\isacharunderscore}{\kern0pt}inf}\ {\isasymlbrace}\isaconst{roNot}{\isasymrbrace}\ {\isasymlbrace}\isaconst{roOr}{\isasymrbrace}\ {\isasymlbrace}\isaconst{roEq}{\isasymrbrace}\ {\isadigit{1}}{\isadigit{0}}\ {\isadigit{1}}{\isadigit{1}}{\isacharparenright}{\kern0pt}\ \isaconst{True}\ {\isacharbraceleft}{\kern0pt}{\isacharbar}{\kern0pt}{\isacharbar}{\kern0pt}{\isacharbraceright}{\kern0pt}\ {\isacharparenleft}{\kern0pt}\isactrlbold {\isasymnot}\isactrlbold v\isactrlsub {\isadigit{0}}\ \isactrlbold {\isacharequal}{\kern0pt}\ \isactrlbold v\isactrlsub {\isadigit{0}}{\isacharparenright}{\kern0pt}{\isacharparenright}{\kern0pt}}%
}%
\SNIP{Hybrids-Paper-Statements:thm:cz-tblS-accept-read-0}{%
\isakeywordONE{thm}\isamarkupfalse%
\ cz{\isacharunderscore}{\kern0pt}tblS{\isacharunderscore}{\kern0pt}accept{\isacharunderscore}{\kern0pt}read%
\isanewline%
}%
\SNIP{Hybrids-Paper-Statements:thm:cz-tblS-accept-read-1}{%
\isa{{\isasymemptyset}\ {\isasymturnstile}\ \isaconst{iChkD}\ {\isacharparenleft}{\kern0pt}\isaconst{drvChkIdxG}\ {\isacharparenleft}{\kern0pt}\isaconst{cz{\isacharunderscore}{\kern0pt}tblS}\ \isavar{wac}{\isacharparenright}{\kern0pt}{\isacharparenright}{\kern0pt}\ {\isacharparenleft}{\kern0pt}\isactrlbold n\isavar{L}{\isacharparenright}{\kern0pt}\ {\isacharparenleft}{\kern0pt}\isactrlbold n{\isasymlbrace}\isavar{c}{\isasymrbrace}{\isacharparenright}{\kern0pt}\ {\isasymLongrightarrow}\ {\isasymexists}\isabound{P}{\isachardot}{\kern0pt}\ \isavar{L}\ {\isacharequal}{\kern0pt}\ {\isasymlbrace}\isabound{P}{\isasymrbrace}\ {\isasymand}\ \isaconst{prf{\isacharunderscore}{\kern0pt}derives{\isachardot}{\kern0pt}proves}\ {\isacharparenleft}{\kern0pt}\isaconst{cz{\isacharunderscore}{\kern0pt}DR}\ {\isacharparenleft}{\kern0pt}\isaconst{cz{\isacharunderscore}{\kern0pt}relS{\isacharprime}{\kern0pt}}\ \isavar{wac}{\isacharparenright}{\kern0pt}{\isacharparenright}{\kern0pt}\ \isabound{P}\ {\isasymemptyset}\ \isavar{c}\ {\isasymand}\ \isaconst{cz{\isacharunderscore}{\kern0pt}gprf}\ \isabound{P}}%
}%
\SNIP{Hybrids-Paper-Statements:thm:cz-tblS-accept-thm-0}{%
\isakeywordONE{thm}\isamarkupfalse%
\ cz{\isacharunderscore}{\kern0pt}tblS{\isacharunderscore}{\kern0pt}accept{\isacharunderscore}{\kern0pt}thm%
\isanewline%
}%
\SNIP{Hybrids-Paper-Statements:thm:cz-tblS-accept-thm-1}{%
\isa{{\isasymlbrakk}{\isasymemptyset}\ {\isasymturnstile}\ \isaconst{iChkD}\ {\isacharparenleft}{\kern0pt}\isaconst{drvChkIdxG}\ {\isacharparenleft}{\kern0pt}\isaconst{cz{\isacharunderscore}{\kern0pt}tblS}\ \isavar{wac}{\isacharparenright}{\kern0pt}{\isacharparenright}{\kern0pt}\ {\isacharparenleft}{\kern0pt}\isactrlbold n\isavar{L}{\isacharparenright}{\kern0pt}\ {\isacharparenleft}{\kern0pt}\isactrlbold n{\isasymlbrace}\isavar{c}{\isasymrbrace}{\isacharparenright}{\kern0pt}{\isacharsemicolon}{\kern0pt}\ \isaconst{zf{\isacharunderscore}{\kern0pt}syntax{\isachardot}{\kern0pt}zz{\isacharunderscore}{\kern0pt}zwf}\ {\isasymlbrace}\isaconst{roNot}{\isasymrbrace}\ {\isasymlbrace}\isaconst{roOr}{\isasymrbrace}\ {\isasymlbrace}\isaconst{roEq}{\isasymrbrace}\ {\isadigit{1}}{\isadigit{0}}\ {\isadigit{1}}{\isadigit{1}}\ \isavar{c}{\isasymrbrakk}\ {\isasymLongrightarrow}\ \isaconst{gzthm}\ \isavar{wac}\ {\isacharbraceleft}{\kern0pt}{\isacharbar}{\kern0pt}{\isacharbar}{\kern0pt}{\isacharbraceright}{\kern0pt}\ \isavar{c}}%
}%
\SNIP{Hybrids-Paper-Statements:thm:cz-tblS-accepts-iff-0}{%
\isakeywordONE{thm}\isamarkupfalse%
\ cz{\isacharunderscore}{\kern0pt}tblS{\isacharunderscore}{\kern0pt}accepts{\isacharunderscore}{\kern0pt}iff%
\isanewline%
}%
\SNIP{Hybrids-Paper-Statements:thm:cz-tblS-accepts-iff-1}{%
\isa{{\isacharparenleft}{\kern0pt}{\isasymexists}\isabound{L}{\isachardot}{\kern0pt}\ {\isasymemptyset}\ {\isasymturnstile}\ \isaconst{iChkD}\ {\isacharparenleft}{\kern0pt}\isaconst{drvChkIdxG}\ {\isacharparenleft}{\kern0pt}\isaconst{cz{\isacharunderscore}{\kern0pt}tblS}\ \isavar{wac}{\isacharparenright}{\kern0pt}{\isacharparenright}{\kern0pt}\ {\isacharparenleft}{\kern0pt}\isactrlbold n\isabound{L}{\isacharparenright}{\kern0pt}\ {\isacharparenleft}{\kern0pt}\isactrlbold n{\isasymlbrace}\isavar{c}{\isasymrbrace}{\isacharparenright}{\kern0pt}{\isacharparenright}{\kern0pt}\ {\isacharequal}{\kern0pt}\ {\isacharparenleft}{\kern0pt}\isaconst{zf{\isacharunderscore}{\kern0pt}syntax{\isachardot}{\kern0pt}zz{\isacharunderscore}{\kern0pt}zwf}\ {\isasymlbrace}\isaconst{roNot}{\isasymrbrace}\ {\isasymlbrace}\isaconst{roOr}{\isasymrbrace}\ {\isasymlbrace}\isaconst{roEq}{\isasymrbrace}\ {\isadigit{1}}{\isadigit{0}}\ {\isadigit{1}}{\isadigit{1}}\ \isavar{c}\ {\isasymand}\ \isaconst{gzthm}\ \isavar{wac}\ {\isacharbraceleft}{\kern0pt}{\isacharbar}{\kern0pt}{\isacharbar}{\kern0pt}{\isacharbraceright}{\kern0pt}\ \isavar{c}\ {\isasymor}\ {\isacharparenleft}{\kern0pt}{\isasymexists}\isabound{w}{\isachardot}{\kern0pt}\ \isavar{c}\ {\isacharequal}{\kern0pt}\ \isaconst{trmVar}\ \isabound{w}\ \isactrlbold {\isasymor}\ \isactrlbold {\isasymnot}\isaconst{trmVar}\ \isabound{w}{\isacharparenright}{\kern0pt}{\isacharparenright}{\kern0pt}}%
}%
\SNIP{Hybrids-Paper-Statements:thm:cz-tblS-crows-0}{%
\isakeywordONE{thm}\isamarkupfalse%
\ cz{\isacharunderscore}{\kern0pt}tblS{\isacharunderscore}{\kern0pt}crows%
\isanewline%
}%
\SNIP{Hybrids-Paper-Statements:thm:cz-tblS-crows-1}{%
\isa{\isaconst{crows}\ {\isacharparenleft}{\kern0pt}\isaconst{cz{\isacharunderscore}{\kern0pt}tblS}\ \isavar{wac}{\isacharparenright}{\kern0pt}\ {\isacharparenleft}{\kern0pt}\isaconst{cz{\isacharunderscore}{\kern0pt}relS}\ \isavar{wac}{\isacharparenright}{\kern0pt}}%
}%
\SNIP{Hybrids-Paper-Statements:thm:dcmp-2-0}{%
\isakeywordONE{thm}\isamarkupfalse%
\ dcmp{\isacharunderscore}{\kern0pt}{\isadigit{2}}%
\isanewline%
}%
\SNIP{Hybrids-Paper-Statements:thm:dcmp-2-1}{%
\isa{{\isasymlbrakk}\isavar{{\isasymGamma}}\ {\isasymturnstile}\ \isavar{u}\ \isactrlbold N{\isacharsemicolon}{\kern0pt}\ \isavar{{\isasymGamma}}\ {\isasymturnstile}\ \isavar{v}\ \isactrlbold N{\isasymrbrakk}\ {\isasymLongrightarrow}\ \isavar{{\isasymGamma}}\ {\isasymturnstile}\ \isaconst{dcmp}\ \isactrlbold {\isasymcdot}\ {\isacharparenleft}{\kern0pt}\isactrlbold n{\isadigit{2}}{\isacharparenright}{\kern0pt}\ \isactrlbold {\isasymcdot}\ \isavar{u}\ \isactrlbold {\isasymcdot}\ \isavar{v}\ \isactrlbold {\isacharequal}{\kern0pt}\ \isavar{u}}%
}%
\SNIP{Hybrids-Paper-Statements:thm:dcmp-cmp-eq-0}{%
\isakeywordONE{thm}\isamarkupfalse%
\ dcmp{\isacharunderscore}{\kern0pt}cmp{\isacharunderscore}{\kern0pt}eq%
\isanewline%
}%
\SNIP{Hybrids-Paper-Statements:thm:dcmp-cmp-eq-1}{%
\isa{{\isasymlbrakk}\isavar{{\isasymGamma}}\ {\isasymturnstile}\ \isavar{u}\ \isactrlbold N{\isacharsemicolon}{\kern0pt}\ \isavar{{\isasymGamma}}\ {\isasymturnstile}\ \isavar{v}\ \isactrlbold N{\isasymrbrakk}\ {\isasymLongrightarrow}\ \isavar{{\isasymGamma}}\ {\isasymturnstile}\ \isaconst{dcmp}\ \isactrlbold {\isasymcdot}\ {\isacharparenleft}{\kern0pt}\isactrlbold n{\isasymlbrace}\isavar{f}{\isasymrbrace}{\isacharparenright}{\kern0pt}\ \isactrlbold {\isasymcdot}\ \isavar{u}\ \isactrlbold {\isasymcdot}\ \isavar{v}\ \isactrlbold {\isacharequal}{\kern0pt}\ \isaconst{cmp}\ \isavar{f}\ \isactrlbold {\isasymcdot}\ \isavar{u}\ \isactrlbold {\isasymcdot}\ \isavar{v}}%
}%
\SNIP{Hybrids-Paper-Statements:thm:dcmp-constCode-0}{%
\isakeywordONE{thm}\isamarkupfalse%
\ dcmp{\isacharunderscore}{\kern0pt}constCode%
\isanewline%
}%
\SNIP{Hybrids-Paper-Statements:thm:dcmp-constCode-1}{%
\isa{{\isasymlbrakk}\isavar{{\isasymGamma}}\ {\isasymturnstile}\ \isavar{c}\ \isactrlbold N{\isacharsemicolon}{\kern0pt}\ \isavar{{\isasymGamma}}\ {\isasymturnstile}\ \isavar{u}\ \isactrlbold N{\isacharsemicolon}{\kern0pt}\ \isavar{{\isasymGamma}}\ {\isasymturnstile}\ \isavar{v}\ \isactrlbold N{\isasymrbrakk}\ {\isasymLongrightarrow}\ \isavar{{\isasymGamma}}\ {\isasymturnstile}\ \isaconst{dcmp}\ \isactrlbold {\isasymcdot}\ {\isacharparenleft}{\kern0pt}\isaconst{cmp}\ \isaconst{prConstCode}\ \isactrlbold {\isasymcdot}\ \isactrlbold {\isadigit{0}}\ \isactrlbold {\isasymcdot}\ \isavar{c}{\isacharparenright}{\kern0pt}\ \isactrlbold {\isasymcdot}\ \isavar{u}\ \isactrlbold {\isasymcdot}\ \isavar{v}\ \isactrlbold {\isacharequal}{\kern0pt}\ \isavar{c}}%
}%
\SNIP{Hybrids-Paper-Statements:thm:dcmp-sub-open-0}{%
\isakeywordONE{thm}\isamarkupfalse%
\ dcmp{\isacharunderscore}{\kern0pt}sub{\isacharunderscore}{\kern0pt}open%
\isanewline%
}%
\SNIP{Hybrids-Paper-Statements:thm:dcmp-sub-open-1}{%
\isa{{\isasymlbrakk}\isavar{{\isasymGamma}}\ {\isasymturnstile}\ \isavar{g}\ \isactrlbold N{\isacharsemicolon}{\kern0pt}\ \isavar{{\isasymGamma}}\ {\isasymturnstile}\ \isavar{h{\isadigit{1}}{\isachardot}{\kern0pt}{\isadigit{0}}}\ \isactrlbold N{\isacharsemicolon}{\kern0pt}\ \isavar{{\isasymGamma}}\ {\isasymturnstile}\ \isavar{h{\isadigit{2}}{\isachardot}{\kern0pt}{\isadigit{0}}}\ \isactrlbold N{\isacharsemicolon}{\kern0pt}\ \isavar{{\isasymGamma}}\ {\isasymturnstile}\ \isaconst{dcmp}\ \isactrlbold {\isasymcdot}\ \isavar{h{\isadigit{1}}{\isachardot}{\kern0pt}{\isadigit{0}}}\ \isactrlbold {\isasymcdot}\ \isavar{u}\ \isactrlbold {\isasymcdot}\ \isavar{v}\ \isactrlbold {\isacharequal}{\kern0pt}\ \isavar{a}{\isacharsemicolon}{\kern0pt}\ \isavar{{\isasymGamma}}\ {\isasymturnstile}\ \isaconst{dcmp}\ \isactrlbold {\isasymcdot}\ \isavar{h{\isadigit{2}}{\isachardot}{\kern0pt}{\isadigit{0}}}\ \isactrlbold {\isasymcdot}\ \isavar{u}\ \isactrlbold {\isasymcdot}\ \isavar{v}\ \isactrlbold {\isacharequal}{\kern0pt}\ \isavar{b}{\isacharsemicolon}{\kern0pt}\ \isavar{{\isasymGamma}}\ {\isasymturnstile}\ \isaconst{dcmp}\ \isactrlbold {\isasymcdot}\ \isavar{g}\ \isactrlbold {\isasymcdot}\ \isavar{a}\ \isactrlbold {\isasymcdot}\ \isavar{b}\ \isactrlbold {\isacharequal}{\kern0pt}\ \isavar{d}{\isasymrbrakk}\ {\isasymLongrightarrow}\ \isavar{{\isasymGamma}}\ {\isasymturnstile}\ \isaconst{dcmp}\ \isactrlbold {\isasymcdot}\ \isaconst{subCode}\ \isavar{g}\ \isavar{h{\isadigit{1}}{\isachardot}{\kern0pt}{\isadigit{0}}}\ \isavar{h{\isadigit{2}}{\isachardot}{\kern0pt}{\isadigit{0}}}\ \isactrlbold {\isasymcdot}\ \isavar{u}\ \isactrlbold {\isasymcdot}\ \isavar{v}\ \isactrlbold {\isacharequal}{\kern0pt}\ \isavar{d}}%
}%
\SNIP{Hybrids-Paper-Statements:thm:df-canon-N-0}{%
\isakeywordONE{thm}\isamarkupfalse%
\ df{\isacharunderscore}{\kern0pt}canon{\isacharunderscore}{\kern0pt}N%
\isanewline%
}%
\SNIP{Hybrids-Paper-Statements:thm:df-canon-N-1}{%
\isa{{\isasymemptyset}\ {\isasymturnstile}\ \isaconst{dper}\ \isaconst{DN}\ \isavar{c}\ \isavar{c}\ {\isasymLongrightarrow}\ {\isasymexists}\isabound{n}{\isachardot}{\kern0pt}\ {\isasymemptyset}\ {\isasymturnstile}\ \isaconst{cmVal}\ \isavar{c}\ {\isacharparenleft}{\kern0pt}\isactrlbold n\isabound{n}{\isacharparenright}{\kern0pt}}%
}%
\SNIP{Hybrids-Paper-Statements:thm:df-canon-N-unique-0}{%
\isakeywordONE{thm}\isamarkupfalse%
\ df{\isacharunderscore}{\kern0pt}canon{\isacharunderscore}{\kern0pt}N{\isacharunderscore}{\kern0pt}unique%
\isanewline%
}%
\SNIP{Hybrids-Paper-Statements:thm:df-canon-N-unique-1}{%
\isa{{\isasymlbrakk}{\isasymemptyset}\ {\isasymturnstile}\ \isavar{c}\ \isactrlbold N{\isacharsemicolon}{\kern0pt}\ {\isasymemptyset}\ {\isasymturnstile}\ \isaconst{cmVal}\ \isavar{c}\ {\isacharparenleft}{\kern0pt}\isactrlbold n\isavar{a}{\isacharparenright}{\kern0pt}{\isacharsemicolon}{\kern0pt}\ {\isasymemptyset}\ {\isasymturnstile}\ \isaconst{cmVal}\ \isavar{c}\ {\isacharparenleft}{\kern0pt}\isactrlbold n\isavar{b}{\isacharparenright}{\kern0pt}{\isasymrbrakk}\ {\isasymLongrightarrow}\ \isavar{a}\ {\isacharequal}{\kern0pt}\ \isavar{b}}%
}%
\SNIP{Hybrids-Paper-Statements:thm:df-sat-0}{%
\isakeywordONE{thm}\isamarkupfalse%
\ df{\isacharunderscore}{\kern0pt}sat%
\isanewline%
}%
\SNIP{Hybrids-Paper-Statements:thm:df-sat-1}{%
\isa{{\isasymlbrakk}\isavar{{\isasymGamma}}\ {\isasymturnstile}\ \isaconst{dfJn}\ \isavar{x}\ \isavar{x{\isacharprime}{\kern0pt}}{\isacharsemicolon}{\kern0pt}\ \isavar{{\isasymGamma}}\ {\isasymturnstile}\ \isaconst{dfJn}\ \isavar{y}\ \isavar{y{\isacharprime}{\kern0pt}}{\isacharsemicolon}{\kern0pt}\ \isavar{{\isasymGamma}}\ {\isasymturnstile}\ \isaconst{dper}\ \isavar{B}\ \isavar{x{\isacharprime}{\kern0pt}}\ \isavar{y{\isacharprime}{\kern0pt}}{\isacharsemicolon}{\kern0pt}\ \isavar{{\isasymGamma}}\ {\isasymturnstile}\ \isavar{x}\ \isactrlbold N{\isacharsemicolon}{\kern0pt}\ \isavar{{\isasymGamma}}\ {\isasymturnstile}\ \isavar{y}\ \isactrlbold N{\isacharsemicolon}{\kern0pt}\ \isavar{{\isasymGamma}}\ {\isasymturnstile}\ \isavar{x{\isacharprime}{\kern0pt}}\ \isactrlbold N{\isacharsemicolon}{\kern0pt}\ \isavar{{\isasymGamma}}\ {\isasymturnstile}\ \isavar{y{\isacharprime}{\kern0pt}}\ \isactrlbold N{\isasymrbrakk}\ {\isasymLongrightarrow}\ \isavar{{\isasymGamma}}\ {\isasymturnstile}\ \isaconst{dper}\ \isavar{B}\ \isavar{x}\ \isavar{y}}%
}%
\SNIP{Hybrids-Paper-Statements:thm:df-sym-0}{%
\isakeywordONE{thm}\isamarkupfalse%
\ df{\isacharunderscore}{\kern0pt}sym%
\isanewline%
}%
\SNIP{Hybrids-Paper-Statements:thm:df-sym-1}{%
\isa{{\isasymlbrakk}\isavar{{\isasymGamma}}\ {\isasymturnstile}\ \isaconst{dper}\ \isavar{B}\ \isavar{x}\ \isavar{y}{\isacharsemicolon}{\kern0pt}\ \isavar{{\isasymGamma}}\ {\isasymturnstile}\ \isavar{x}\ \isactrlbold N{\isacharsemicolon}{\kern0pt}\ \isavar{{\isasymGamma}}\ {\isasymturnstile}\ \isavar{y}\ \isactrlbold N{\isasymrbrakk}\ {\isasymLongrightarrow}\ \isavar{{\isasymGamma}}\ {\isasymturnstile}\ \isaconst{dper}\ \isavar{B}\ \isavar{y}\ \isavar{x}}%
}%
\SNIP{Hybrids-Paper-Statements:thm:df-trans-0}{%
\isakeywordONE{thm}\isamarkupfalse%
\ df{\isacharunderscore}{\kern0pt}trans%
\isanewline%
}%
\SNIP{Hybrids-Paper-Statements:thm:df-trans-1}{%
\isa{{\isasymlbrakk}\isavar{{\isasymGamma}}\ {\isasymturnstile}\ \isaconst{dper}\ \isavar{B}\ \isavar{x}\ \isavar{y}{\isacharsemicolon}{\kern0pt}\ \isavar{{\isasymGamma}}\ {\isasymturnstile}\ \isaconst{dper}\ \isavar{B}\ \isavar{y}\ \isavar{z}{\isacharsemicolon}{\kern0pt}\ \isavar{{\isasymGamma}}\ {\isasymturnstile}\ \isavar{x}\ \isactrlbold N{\isacharsemicolon}{\kern0pt}\ \isavar{{\isasymGamma}}\ {\isasymturnstile}\ \isavar{y}\ \isactrlbold N{\isacharsemicolon}{\kern0pt}\ \isavar{{\isasymGamma}}\ {\isasymturnstile}\ \isavar{z}\ \isactrlbold N{\isasymrbrakk}\ {\isasymLongrightarrow}\ \isavar{{\isasymGamma}}\ {\isasymturnstile}\ \isaconst{dper}\ \isavar{B}\ \isavar{x}\ \isavar{z}}%
}%
\SNIP{Hybrids-Paper-Statements:thm:fc-acc-B-0}{%
\isakeywordONE{thm}\isamarkupfalse%
\ fc{\isacharunderscore}{\kern0pt}acc{\isacharunderscore}{\kern0pt}B%
\isanewline%
}%
\SNIP{Hybrids-Paper-Statements:thm:fc-acc-B-1}{%
\isa{\isavar{{\isasymDelta}}\ {\isasymturnstile}\ \isavar{x}\ \isactrlbold N\ {\isasymLongrightarrow}\ \isavar{{\isasymDelta}}\ {\isasymturnstile}\ \isaconst{cmp}\ {\isacharparenleft}{\kern0pt}\isaconst{validChkD}\ \isavar{Dt}{\isacharparenright}{\kern0pt}\ \isactrlbold {\isasymcdot}\ \isavar{x}\ \isactrlbold {\isasymcdot}\ \isavar{x}\ \isactrlbold {\isacharequal}{\kern0pt}\ \isactrlbold n\isaconst{Suc}\ {\isadigit{0}}\ \isactrlbold B}%
}%
\SNIP{Hybrids-Paper-Statements:thm:fc-nest-nil-0}{%
\isakeywordONE{thm}\isamarkupfalse%
\ fc{\isacharunderscore}{\kern0pt}nest{\isacharunderscore}{\kern0pt}nil%
\isanewline%
}%
\SNIP{Hybrids-Paper-Statements:thm:fc-nest-nil-1}{%
\isa{{\isasymlbrakk}\isavar{{\isasymDelta}}\ {\isasymturnstile}\ \isavar{k}\ \isactrlbold N{\isacharsemicolon}{\kern0pt}\ \isavar{{\isasymDelta}}\ {\isasymturnstile}\ \isaconst{cmp}\ {\isacharparenleft}{\kern0pt}\isaconst{orNestIdx}\ {\isacharbrackleft}{\kern0pt}{\isacharbrackright}{\kern0pt}{\isacharparenright}{\kern0pt}\ \isactrlbold {\isasymcdot}\ \isaconst{cpPair}\ {\isacharparenleft}{\kern0pt}\isaconst{cpSnd}\ \isavar{k}{\isacharparenright}{\kern0pt}\ {\isacharparenleft}{\kern0pt}\isaconst{cpFst}\ {\isacharparenleft}{\kern0pt}\isaconst{cpFst}\ \isavar{k}{\isacharparenright}{\kern0pt}{\isacharparenright}{\kern0pt}\ \isactrlbold {\isasymcdot}\ \isaconst{cpSnd}\ {\isacharparenleft}{\kern0pt}\isaconst{cpFst}\ \isavar{k}{\isacharparenright}{\kern0pt}\ \isactrlbold {\isasymnoteq}\ \isactrlbold {\isadigit{0}}{\isacharsemicolon}{\kern0pt}\ \isaconst{wft}\ \isavar{c}{\isasymrbrakk}\ {\isasymLongrightarrow}\ \isavar{{\isasymDelta}}\ {\isasymturnstile}\ \isavar{c}}%
}%
\SNIP{Hybrids-Paper-Statements:thm:fc-nest-split-0}{%
\isakeywordONE{thm}\isamarkupfalse%
\ fc{\isacharunderscore}{\kern0pt}nest{\isacharunderscore}{\kern0pt}split%
\isanewline%
}%
\SNIP{Hybrids-Paper-Statements:thm:fc-nest-split-1}{%
\isa{{\isasymlbrakk}\isavar{{\isasymDelta}}\ {\isasymturnstile}\ \isavar{k}\ \isactrlbold N{\isacharsemicolon}{\kern0pt}\ \isavar{{\isasymDelta}}\ {\isasymturnstile}\ \isaconst{cmp}\ {\isacharparenleft}{\kern0pt}\isaconst{orNestIdx}\ {\isacharparenleft}{\kern0pt}\isavar{E}\ {\isacharhash}{\kern0pt}\ \isavar{Es}{\isacharparenright}{\kern0pt}{\isacharparenright}{\kern0pt}\ \isactrlbold {\isasymcdot}\ \isaconst{cpPair}\ {\isacharparenleft}{\kern0pt}\isaconst{cpSnd}\ \isavar{k}{\isacharparenright}{\kern0pt}\ {\isacharparenleft}{\kern0pt}\isaconst{cpFst}\ {\isacharparenleft}{\kern0pt}\isaconst{cpFst}\ \isavar{k}{\isacharparenright}{\kern0pt}{\isacharparenright}{\kern0pt}\ \isactrlbold {\isasymcdot}\ \isaconst{cpSnd}\ {\isacharparenleft}{\kern0pt}\isaconst{cpFst}\ \isavar{k}{\isacharparenright}{\kern0pt}\ \isactrlbold {\isasymnoteq}\ \isactrlbold {\isadigit{0}}{\isasymrbrakk}\ {\isasymLongrightarrow}\ \isavar{{\isasymDelta}}\ {\isasymturnstile}\ \isaconst{cmp}\ \isavar{E}\ \isactrlbold {\isasymcdot}\ \isaconst{cpPair}\ {\isacharparenleft}{\kern0pt}\isaconst{cpSnd}\ \isavar{k}{\isacharparenright}{\kern0pt}\ {\isacharparenleft}{\kern0pt}\isaconst{cpFst}\ {\isacharparenleft}{\kern0pt}\isaconst{cpFst}\ \isavar{k}{\isacharparenright}{\kern0pt}{\isacharparenright}{\kern0pt}\ \isactrlbold {\isasymcdot}\ \isaconst{cpSnd}\ {\isacharparenleft}{\kern0pt}\isaconst{cpFst}\ \isavar{k}{\isacharparenright}{\kern0pt}\ \isactrlbold {\isasymnoteq}\ \isactrlbold {\isadigit{0}}\ \isactrlbold {\isasymor}\ \isaconst{cmp}\ {\isacharparenleft}{\kern0pt}\isaconst{orNestIdx}\ \isavar{Es}{\isacharparenright}{\kern0pt}\ \isactrlbold {\isasymcdot}\ \isaconst{cpPair}\ {\isacharparenleft}{\kern0pt}\isaconst{cpSnd}\ \isavar{k}{\isacharparenright}{\kern0pt}\ {\isacharparenleft}{\kern0pt}\isaconst{cpFst}\ {\isacharparenleft}{\kern0pt}\isaconst{cpFst}\ \isavar{k}{\isacharparenright}{\kern0pt}{\isacharparenright}{\kern0pt}\ \isactrlbold {\isasymcdot}\ \isaconst{cpSnd}\ {\isacharparenleft}{\kern0pt}\isaconst{cpFst}\ \isavar{k}{\isacharparenright}{\kern0pt}\ \isactrlbold {\isasymnoteq}\ \isactrlbold {\isadigit{0}}}%
}%
\SNIP{Hybrids-Paper-Statements:thm:fix-step-0}{%
\isakeywordONE{thm}\isamarkupfalse%
\ fix{\isacharunderscore}{\kern0pt}step%
\isanewline%
}%
\SNIP{Hybrids-Paper-Statements:thm:fix-step-1}{%
\isa{\isaconst{wft}\ \isavar{f}\ {\isasymLongrightarrow}\ \isaconst{hstep}\ {\isacharparenleft}{\kern0pt}\isaconst{trmFix}\ \isavar{f}{\isacharparenright}{\kern0pt}\ {\isacharparenleft}{\kern0pt}\isavar{f}\ \isactrlbold {\isasymcdot}\ \isaconst{trmFix}\ \isavar{f}{\isacharparenright}{\kern0pt}}%
}%
\SNIP{Hybrids-Paper-Statements:thm:gapSub-self-free-0}{%
\isakeywordONE{thm}\isamarkupfalse%
\ gapSub{\isacharunderscore}{\kern0pt}self{\isacharunderscore}{\kern0pt}free%
\isanewline%
}%
\SNIP{Hybrids-Paper-Statements:thm:gapSub-self-free-1}{%
\isa{\isavar{{\isasymGamma}}\ {\isasymturnstile}\ \isavar{u}\ \isactrlbold N\ {\isasymLongrightarrow}\ \isavar{{\isasymGamma}}\ {\isasymturnstile}\ \isaconst{gapSub}\ \isavar{u}\ \isavar{u}\ \isactrlbold {\isacharequal}{\kern0pt}\ \isactrlbold {\isadigit{0}}}%
}%
\SNIP{Hybrids-Paper-Statements:thm:gfold-hq-iChkD-0}{%
\isakeywordONE{thm}\isamarkupfalse%
\ gfold{\isacharunderscore}{\kern0pt}hq{\isacharunderscore}{\kern0pt}iChkD%
\isanewline%
}%
\SNIP{Hybrids-Paper-Statements:thm:gfold-hq-iChkD-1}{%
\isa{{\isasymlbrakk}\isavar{{\isasymGamma}}\ {\isasymturnstile}\ \isavar{p}\ \isactrlbold N{\isacharsemicolon}{\kern0pt}\ \isavar{{\isasymGamma}}\ {\isasymturnstile}\ \isavar{c}\ \isactrlbold N{\isasymrbrakk}\ {\isasymLongrightarrow}\ \isavar{{\isasymGamma}}\ {\isasymturnstile}\ \isaconst{iChkD}\ \isavar{Dt}\ \isavar{p}\ \isavar{c}\ \isactrlbold B}%
}%
\SNIP{Hybrids-Paper-Statements:thm:gfold-root-rga-0}{%
\isakeywordONE{thm}\isamarkupfalse%
\ gfold{\isacharunderscore}{\kern0pt}root{\isacharunderscore}{\kern0pt}rga%
\isanewline%
}%
\SNIP{Hybrids-Paper-Statements:thm:gfold-root-rga-1}{%
\isa{{\isasymlbrakk}\isavar{{\isasymGamma}}\ {\isasymturnstile}\ \isavar{p}\ \isactrlbold N{\isacharsemicolon}{\kern0pt}\ \isavar{{\isasymGamma}}\ {\isasymturnstile}\ \isaconst{iChkD}\ \isavar{Dt}\ \isavar{p}\ \isavar{c}{\isasymrbrakk}\ {\isasymLongrightarrow}\ \isavar{{\isasymGamma}}\ {\isasymturnstile}\ \isaconst{cmp}\ {\isacharparenleft}{\kern0pt}\isaconst{validChkD}\ \isavar{Dt}{\isacharparenright}{\kern0pt}\ \isactrlbold {\isasymcdot}\ \isavar{p}\ \isactrlbold {\isasymcdot}\ \isavar{p}\ \isactrlbold {\isacharequal}{\kern0pt}\ \isactrlbold n\isaconst{Suc}\ {\isadigit{0}}\isasep\isanewline%
}%
\SNIP{Hybrids-Paper-Statements:thm:gfold-root-rga-2}{%
{\isasymlbrakk}\isavar{{\isasymGamma}}\ {\isasymturnstile}\ \isavar{p}\ \isactrlbold N{\isacharsemicolon}{\kern0pt}\ \isavar{{\isasymGamma}}\ {\isasymturnstile}\ \isaconst{iChkD}\ \isavar{Dt}\ \isavar{p}\ \isavar{c}{\isasymrbrakk}\ {\isasymLongrightarrow}\ \isavar{{\isasymGamma}}\ {\isasymturnstile}\ \isaconst{cpFst}\ {\isacharparenleft}{\kern0pt}\isaconst{trmPredR}\ \isavar{p}{\isacharparenright}{\kern0pt}\ \isactrlbold N\isasep\isanewline%
}%
\SNIP{Hybrids-Paper-Statements:thm:gfold-root-rga-3}{%
{\isasymlbrakk}\isavar{{\isasymGamma}}\ {\isasymturnstile}\ \isavar{p}\ \isactrlbold N{\isacharsemicolon}{\kern0pt}\ \isavar{{\isasymGamma}}\ {\isasymturnstile}\ \isaconst{iChkD}\ \isavar{Dt}\ \isavar{p}\ \isavar{c}{\isasymrbrakk}\ {\isasymLongrightarrow}\ \isavar{{\isasymGamma}}\ {\isasymturnstile}\ \isaconst{gapSub}\ {\isacharparenleft}{\kern0pt}\isactrlbold S\ \isactrlbold {\isadigit{0}}{\isacharparenright}{\kern0pt}\ {\isacharparenleft}{\kern0pt}\isaconst{cmp}\ \isaconst{length{\isacharunderscore}{\kern0pt}encIdx}\ \isactrlbold {\isasymcdot}\ \isavar{p}\ \isactrlbold {\isasymcdot}\ \isavar{p}{\isacharparenright}{\kern0pt}\ \isactrlbold {\isacharequal}{\kern0pt}\ \isactrlbold {\isadigit{0}}\isasep\isanewline%
}%
\SNIP{Hybrids-Paper-Statements:thm:gfold-root-rga-4}{%
{\isasymlbrakk}\isavar{{\isasymGamma}}\ {\isasymturnstile}\ \isavar{p}\ \isactrlbold N{\isacharsemicolon}{\kern0pt}\ \isavar{{\isasymGamma}}\ {\isasymturnstile}\ \isaconst{iChkD}\ \isavar{Dt}\ \isavar{p}\ \isavar{c}{\isasymrbrakk}\ {\isasymLongrightarrow}\ \isavar{{\isasymGamma}}\ {\isasymturnstile}\ \isaconst{lstIdx}\ \isavar{p}\ \isactrlbold {\isadigit{0}}\ \isactrlbold {\isacharequal}{\kern0pt}\ \isaconst{cpFst}\ {\isacharparenleft}{\kern0pt}\isaconst{trmPredR}\ \isavar{p}{\isacharparenright}{\kern0pt}\isasep\isanewline%
}%
\SNIP{Hybrids-Paper-Statements:thm:gfold-root-rga-5}{%
{\isasymlbrakk}\isavar{{\isasymGamma}}\ {\isasymturnstile}\ \isavar{p}\ \isactrlbold N{\isacharsemicolon}{\kern0pt}\ \isavar{{\isasymGamma}}\ {\isasymturnstile}\ \isaconst{iChkD}\ \isavar{Dt}\ \isavar{p}\ \isavar{c}{\isasymrbrakk}\ {\isasymLongrightarrow}\ \isavar{{\isasymGamma}}\ {\isasymturnstile}\ \isaconst{cmp}\ \isaconst{length{\isacharunderscore}{\kern0pt}encIdx}\ \isactrlbold {\isasymcdot}\ \isaconst{cpFst}\ {\isacharparenleft}{\kern0pt}\isaconst{cpFst}\ {\isacharparenleft}{\kern0pt}\isaconst{trmPredR}\ \isavar{p}{\isacharparenright}{\kern0pt}{\isacharparenright}{\kern0pt}\ \isactrlbold {\isasymcdot}\ \isaconst{cpFst}\ {\isacharparenleft}{\kern0pt}\isaconst{cpFst}\ {\isacharparenleft}{\kern0pt}\isaconst{trmPredR}\ \isavar{p}{\isacharparenright}{\kern0pt}{\isacharparenright}{\kern0pt}\ \isactrlbold {\isacharequal}{\kern0pt}\ \isactrlbold {\isadigit{0}}\isasep\isanewline%
}%
\SNIP{Hybrids-Paper-Statements:thm:gfold-root-rga-6}{%
{\isasymlbrakk}\isavar{{\isasymGamma}}\ {\isasymturnstile}\ \isavar{p}\ \isactrlbold N{\isacharsemicolon}{\kern0pt}\ \isavar{{\isasymGamma}}\ {\isasymturnstile}\ \isaconst{iChkD}\ \isavar{Dt}\ \isavar{p}\ \isavar{c}{\isasymrbrakk}\ {\isasymLongrightarrow}\ \isavar{{\isasymGamma}}\ {\isasymturnstile}\ \isaconst{cpSnd}\ {\isacharparenleft}{\kern0pt}\isaconst{cpFst}\ {\isacharparenleft}{\kern0pt}\isaconst{trmPredR}\ \isavar{p}{\isacharparenright}{\kern0pt}{\isacharparenright}{\kern0pt}\ \isactrlbold {\isacharequal}{\kern0pt}\ \isavar{c}}%
}%
\SNIP{Hybrids-Paper-Statements:thm:gfold-split-0}{%
\isakeywordONE{thm}\isamarkupfalse%
\ gfold{\isacharunderscore}{\kern0pt}split%
\isanewline%
}%
\SNIP{Hybrids-Paper-Statements:thm:gfold-split-1}{%
\isa{{\isasymlbrakk}\isavar{{\isasymGamma}}\ {\isasymturnstile}\ \isavar{x}\ \isactrlbold N{\isacharsemicolon}{\kern0pt}\ \isavar{{\isasymGamma}}\ {\isasymturnstile}\ \isaconst{cmp}\ {\isacharparenleft}{\kern0pt}\isaconst{validChkD}\ \isavar{Dt}{\isacharparenright}{\kern0pt}\ \isactrlbold {\isasymcdot}\ \isavar{x}\ \isactrlbold {\isasymcdot}\ \isavar{x}\ \isactrlbold {\isacharequal}{\kern0pt}\ \isactrlbold n\isaconst{Suc}\ {\isadigit{0}}{\isacharsemicolon}{\kern0pt}\ \isavar{{\isasymGamma}}\ {\isasymturnstile}\ \isavar{x}\ \isactrlbold {\isacharequal}{\kern0pt}\ \isactrlbold S\ \isaconst{trmPredR}\ \isavar{x}{\isasymrbrakk}\ {\isasymLongrightarrow}\ \isavar{{\isasymGamma}}\ {\isasymturnstile}\ \isaconst{trmPredR}\ \isavar{x}\ \isactrlbold N\isasep\isanewline%
}%
\SNIP{Hybrids-Paper-Statements:thm:gfold-split-2}{%
{\isasymlbrakk}\isavar{{\isasymGamma}}\ {\isasymturnstile}\ \isavar{x}\ \isactrlbold N{\isacharsemicolon}{\kern0pt}\ \isavar{{\isasymGamma}}\ {\isasymturnstile}\ \isaconst{cmp}\ {\isacharparenleft}{\kern0pt}\isaconst{validChkD}\ \isavar{Dt}{\isacharparenright}{\kern0pt}\ \isactrlbold {\isasymcdot}\ \isavar{x}\ \isactrlbold {\isasymcdot}\ \isavar{x}\ \isactrlbold {\isacharequal}{\kern0pt}\ \isactrlbold n\isaconst{Suc}\ {\isadigit{0}}{\isacharsemicolon}{\kern0pt}\ \isavar{{\isasymGamma}}\ {\isasymturnstile}\ \isavar{x}\ \isactrlbold {\isacharequal}{\kern0pt}\ \isactrlbold S\ \isaconst{trmPredR}\ \isavar{x}{\isasymrbrakk}\ {\isasymLongrightarrow}\ \isavar{{\isasymGamma}}\ {\isasymturnstile}\ \isaconst{cmp}\ \isavar{Dt}\ \isactrlbold {\isasymcdot}\ \isaconst{cpPair}\ {\isacharparenleft}{\kern0pt}\isaconst{cpSnd}\ {\isacharparenleft}{\kern0pt}\isaconst{trmPredR}\ \isavar{x}{\isacharparenright}{\kern0pt}{\isacharparenright}{\kern0pt}\ {\isacharparenleft}{\kern0pt}\isaconst{cpFst}\ {\isacharparenleft}{\kern0pt}\isaconst{cpFst}\ {\isacharparenleft}{\kern0pt}\isaconst{trmPredR}\ \isavar{x}{\isacharparenright}{\kern0pt}{\isacharparenright}{\kern0pt}{\isacharparenright}{\kern0pt}\ \isactrlbold {\isasymcdot}\ \isaconst{cpSnd}\ {\isacharparenleft}{\kern0pt}\isaconst{cpFst}\ {\isacharparenleft}{\kern0pt}\isaconst{trmPredR}\ \isavar{x}{\isacharparenright}{\kern0pt}{\isacharparenright}{\kern0pt}\ \isactrlbold {\isasymnoteq}\ \isactrlbold {\isadigit{0}}\isasep\isanewline%
}%
\SNIP{Hybrids-Paper-Statements:thm:gfold-split-3}{%
{\isasymlbrakk}\isavar{{\isasymGamma}}\ {\isasymturnstile}\ \isavar{x}\ \isactrlbold N{\isacharsemicolon}{\kern0pt}\ \isavar{{\isasymGamma}}\ {\isasymturnstile}\ \isaconst{cmp}\ {\isacharparenleft}{\kern0pt}\isaconst{validChkD}\ \isavar{Dt}{\isacharparenright}{\kern0pt}\ \isactrlbold {\isasymcdot}\ \isavar{x}\ \isactrlbold {\isasymcdot}\ \isavar{x}\ \isactrlbold {\isacharequal}{\kern0pt}\ \isactrlbold n\isaconst{Suc}\ {\isadigit{0}}{\isacharsemicolon}{\kern0pt}\ \isavar{{\isasymGamma}}\ {\isasymturnstile}\ \isavar{x}\ \isactrlbold {\isacharequal}{\kern0pt}\ \isactrlbold S\ \isaconst{trmPredR}\ \isavar{x}{\isasymrbrakk}\ {\isasymLongrightarrow}\ \isavar{{\isasymGamma}}\ {\isasymturnstile}\ \isaconst{cmp}\ {\isacharparenleft}{\kern0pt}\isaconst{validChkD}\ \isavar{Dt}{\isacharparenright}{\kern0pt}\ \isactrlbold {\isasymcdot}\ \isaconst{cpSnd}\ {\isacharparenleft}{\kern0pt}\isaconst{trmPredR}\ \isavar{x}{\isacharparenright}{\kern0pt}\ \isactrlbold {\isasymcdot}\ \isaconst{cpSnd}\ {\isacharparenleft}{\kern0pt}\isaconst{trmPredR}\ \isavar{x}{\isacharparenright}{\kern0pt}\ \isactrlbold {\isacharequal}{\kern0pt}\ \isactrlbold n\isaconst{Suc}\ {\isadigit{0}}\isasep\isanewline%
}%
\SNIP{Hybrids-Paper-Statements:thm:gfold-split-4}{%
{\isasymlbrakk}\isavar{{\isasymGamma}}\ {\isasymturnstile}\ \isavar{x}\ \isactrlbold N{\isacharsemicolon}{\kern0pt}\ \isavar{{\isasymGamma}}\ {\isasymturnstile}\ \isaconst{cmp}\ {\isacharparenleft}{\kern0pt}\isaconst{validChkD}\ \isavar{Dt}{\isacharparenright}{\kern0pt}\ \isactrlbold {\isasymcdot}\ \isavar{x}\ \isactrlbold {\isasymcdot}\ \isavar{x}\ \isactrlbold {\isacharequal}{\kern0pt}\ \isactrlbold n\isaconst{Suc}\ {\isadigit{0}}{\isacharsemicolon}{\kern0pt}\ \isavar{{\isasymGamma}}\ {\isasymturnstile}\ \isavar{x}\ \isactrlbold {\isacharequal}{\kern0pt}\ \isactrlbold S\ \isaconst{trmPredR}\ \isavar{x}{\isasymrbrakk}\ {\isasymLongrightarrow}\ \isavar{{\isasymGamma}}\ {\isasymturnstile}\ \isaconst{gapSub}\ {\isacharparenleft}{\kern0pt}\isactrlbold S\ \isaconst{cpSnd}\ {\isacharparenleft}{\kern0pt}\isaconst{trmPredR}\ \isavar{x}{\isacharparenright}{\kern0pt}{\isacharparenright}{\kern0pt}\ \isavar{x}\ \isactrlbold {\isacharequal}{\kern0pt}\ \isactrlbold {\isadigit{0}}\isasep\isanewline%
}%
\SNIP{Hybrids-Paper-Statements:thm:gfold-split-5}{%
{\isasymlbrakk}\isavar{{\isasymGamma}}\ {\isasymturnstile}\ \isavar{x}\ \isactrlbold N{\isacharsemicolon}{\kern0pt}\ \isavar{{\isasymGamma}}\ {\isasymturnstile}\ \isaconst{cmp}\ {\isacharparenleft}{\kern0pt}\isaconst{validChkD}\ \isavar{Dt}{\isacharparenright}{\kern0pt}\ \isactrlbold {\isasymcdot}\ \isavar{x}\ \isactrlbold {\isasymcdot}\ \isavar{x}\ \isactrlbold {\isacharequal}{\kern0pt}\ \isactrlbold n\isaconst{Suc}\ {\isadigit{0}}{\isacharsemicolon}{\kern0pt}\ \isavar{{\isasymGamma}}\ {\isasymturnstile}\ \isavar{x}\ \isactrlbold {\isacharequal}{\kern0pt}\ \isactrlbold S\ \isaconst{trmPredR}\ \isavar{x}{\isasymrbrakk}\ {\isasymLongrightarrow}\ \isavar{{\isasymGamma}}\ {\isasymturnstile}\ \isaconst{cmp}\ {\isacharparenleft}{\kern0pt}\isaconst{validChkD}\ \isavar{Dt}{\isacharparenright}{\kern0pt}\ \isactrlbold {\isasymcdot}\ {\isacharparenleft}{\kern0pt}\isactrlbold S\ \isaconst{trmPredR}\ \isavar{x}{\isacharparenright}{\kern0pt}\ \isactrlbold {\isasymcdot}\ {\isacharparenleft}{\kern0pt}\isactrlbold S\ \isaconst{trmPredR}\ \isavar{x}{\isacharparenright}{\kern0pt}\ \isactrlbold {\isacharequal}{\kern0pt}\ \isactrlbold n\isaconst{Suc}\ {\isadigit{0}}\isasep\isanewline%
}%
\SNIP{Hybrids-Paper-Statements:thm:gfold-split-6}{%
{\isasymlbrakk}\isavar{{\isasymGamma}}\ {\isasymturnstile}\ \isavar{x}\ \isactrlbold N{\isacharsemicolon}{\kern0pt}\ \isavar{{\isasymGamma}}\ {\isasymturnstile}\ \isaconst{cmp}\ {\isacharparenleft}{\kern0pt}\isaconst{validChkD}\ \isavar{Dt}{\isacharparenright}{\kern0pt}\ \isactrlbold {\isasymcdot}\ \isavar{x}\ \isactrlbold {\isasymcdot}\ \isavar{x}\ \isactrlbold {\isacharequal}{\kern0pt}\ \isactrlbold n\isaconst{Suc}\ {\isadigit{0}}{\isacharsemicolon}{\kern0pt}\ \isavar{{\isasymGamma}}\ {\isasymturnstile}\ \isavar{x}\ \isactrlbold {\isacharequal}{\kern0pt}\ \isactrlbold S\ \isaconst{trmPredR}\ \isavar{x}{\isasymrbrakk}\ {\isasymLongrightarrow}\ \isavar{{\isasymGamma}}\ {\isasymturnstile}\ \isavar{x}\ \isactrlbold {\isacharequal}{\kern0pt}\ \isaconst{lstCons}\ {\isacharparenleft}{\kern0pt}\isaconst{cpFst}\ {\isacharparenleft}{\kern0pt}\isaconst{trmPredR}\ \isavar{x}{\isacharparenright}{\kern0pt}{\isacharparenright}{\kern0pt}\ {\isacharparenleft}{\kern0pt}\isaconst{cpSnd}\ {\isacharparenleft}{\kern0pt}\isaconst{trmPredR}\ \isavar{x}{\isacharparenright}{\kern0pt}{\isacharparenright}{\kern0pt}}%
}%
\SNIP{Hybrids-Paper-Statements:thm:gi-consistent-gsem-0}{%
\isakeywordONE{thm}\isamarkupfalse%
\ gi{\isacharunderscore}{\kern0pt}consistent{\isacharunderscore}{\kern0pt}gsem%
\isanewline%
}%
\SNIP{Hybrids-Paper-Statements:thm:gi-consistent-gsem-1}{%
\isa{{\isasymnot}\ \isaconst{prf{\isacharunderscore}{\kern0pt}derives{\isachardot}{\kern0pt}entails}\ \isaconst{gi{\isachardot}{\kern0pt}derives}\ {\isasymemptyset}\ {\isacharparenleft}{\kern0pt}\isactrlbold {\isadigit{0}}\ \isactrlbold {\isacharequal}{\kern0pt}\ \isactrlbold {\isadigit{1}}{\isacharparenright}{\kern0pt}}%
}%
\SNIP{Hybrids-Paper-Statements:thm:gi-disj-prop-0}{%
\isakeywordONE{thm}\isamarkupfalse%
\ gi{\isacharunderscore}{\kern0pt}disj{\isacharunderscore}{\kern0pt}prop%
\isanewline%
}%
\SNIP{Hybrids-Paper-Statements:thm:gi-disj-prop-1}{%
\isa{\isaconst{prf{\isacharunderscore}{\kern0pt}derives{\isachardot}{\kern0pt}entails}\ \isaconst{gi{\isachardot}{\kern0pt}derives}\ {\isasymemptyset}\ {\isacharparenleft}{\kern0pt}\isavar{a}\ \isactrlbold {\isasymor}\ \isavar{b}{\isacharparenright}{\kern0pt}\ {\isasymLongrightarrow}\ \isaconst{prf{\isacharunderscore}{\kern0pt}derives{\isachardot}{\kern0pt}entails}\ \isaconst{gi{\isachardot}{\kern0pt}derives}\ {\isasymemptyset}\ \isavar{a}\ {\isasymor}\ \isaconst{prf{\isacharunderscore}{\kern0pt}derives{\isachardot}{\kern0pt}entails}\ \isaconst{gi{\isachardot}{\kern0pt}derives}\ {\isasymemptyset}\ \isavar{b}}%
}%
\SNIP{Hybrids-Paper-Statements:thm:gi-gsem-sound-0}{%
\isakeywordONE{thm}\isamarkupfalse%
\ gi{\isacharunderscore}{\kern0pt}gsem{\isacharunderscore}{\kern0pt}sound%
\isanewline%
}%
\SNIP{Hybrids-Paper-Statements:thm:gi-gsem-sound-1}{%
\isa{\isaconst{gsem{\isacharunderscore}{\kern0pt}sound}\ \isaconst{gi{\isachardot}{\kern0pt}derives}\ \isaconst{gfixStep}}%
}%
\SNIP{Hybrids-Paper-Statements:thm:gi-not-all-witness-0}{%
\isakeywordONE{thm}\isamarkupfalse%
\ gi{\isacharunderscore}{\kern0pt}not{\isacharunderscore}{\kern0pt}all{\isacharunderscore}{\kern0pt}witness%
\isanewline%
}%
\SNIP{Hybrids-Paper-Statements:thm:gi-not-all-witness-1}{%
\isa{\isaconst{prf{\isacharunderscore}{\kern0pt}derives{\isachardot}{\kern0pt}entails}\ \isaconst{gi{\isachardot}{\kern0pt}derives}\ {\isasymemptyset}\ {\isacharparenleft}{\kern0pt}\isactrlbold {\isasymnot}\isactrlbold A\ \isactrlbold {\isasymcdot}\ \isavar{u}{\isacharparenright}{\kern0pt}\ {\isasymLongrightarrow}\ {\isasymexists}\isabound{n}{\isachardot}{\kern0pt}\ \isaconst{prf{\isacharunderscore}{\kern0pt}derives{\isachardot}{\kern0pt}entails}\ \isaconst{gi{\isachardot}{\kern0pt}derives}\ {\isasymemptyset}\ {\isacharparenleft}{\kern0pt}\isactrlbold {\isasymnot}\isavar{u}\ \isactrlbold {\isasymcdot}\ {\isacharparenleft}{\kern0pt}\isactrlbold n\isabound{n}{\isacharparenright}{\kern0pt}{\isacharparenright}{\kern0pt}}%
}%
\SNIP{Hybrids-Paper-Statements:thm:gi-step-split-0}{%
\isakeywordONE{thm}\isamarkupfalse%
\ gi{\isacharunderscore}{\kern0pt}step{\isacharunderscore}{\kern0pt}split%
\isanewline%
}%
\SNIP{Hybrids-Paper-Statements:thm:gi-step-split-1}{%
\isa{\isaconst{gi{\isachardot}{\kern0pt}derives}\ \isavar{P}\ \isavar{{\isasymGamma}}\ \isavar{c}\ {\isasymLongrightarrow}\ \isavar{P}\ {\isasymD}{\isasymlbrakk}\isavar{{\isasymGamma}}\ {\isasymturnstile}\ \isavar{c}{\isasymrbrakk}\ {\isasymor}\ \isaconst{gfixStep}\ \isavar{P}\ \isavar{{\isasymGamma}}\ \isavar{c}}%
}%
\SNIP{Hybrids-Paper-Statements:thm:gma-ex-app-val-0}{%
\isakeywordONE{thm}\isamarkupfalse%
\ gma{\isacharunderscore}{\kern0pt}ex{\isacharunderscore}{\kern0pt}app{\isacharunderscore}{\kern0pt}val%
\isanewline%
}%
\SNIP{Hybrids-Paper-Statements:thm:gma-ex-app-val-1}{%
\isa{{\isasymemptyset}\ {\isasymturnstile}\ \isaconst{cmVal}\ {\isacharparenleft}{\kern0pt}\isaconst{gmkC}\ {\isacharparenleft}{\kern0pt}\isaconst{gms{\isacharunderscore}{\kern0pt}erO}\ {\isacharparenleft}{\kern0pt}\isaconst{gmlApp}\ \isaconst{gma{\isacharunderscore}{\kern0pt}ex{\isacharunderscore}{\kern0pt}A{\isadigit{0}}}\ \isaconst{gma{\isacharunderscore}{\kern0pt}ex{\isacharunderscore}{\kern0pt}sc}{\isacharparenright}{\kern0pt}{\isacharparenright}{\kern0pt}\ {\isacharbrackleft}{\kern0pt}{\isacharbrackright}{\kern0pt}{\isacharparenright}{\kern0pt}\ {\isacharparenleft}{\kern0pt}\isactrlbold n{\isadigit{1}}{\isacharparenright}{\kern0pt}}%
}%
\SNIP{Hybrids-Paper-Statements:thm:gma-omv-and-0}{%
\isakeywordONE{thm}\isamarkupfalse%
\ gma{\isacharunderscore}{\kern0pt}omv{\isacharunderscore}{\kern0pt}and%
\isanewline%
}%
\SNIP{Hybrids-Paper-Statements:thm:gma-omv-and-1}{%
\isa{\isaconst{omv}\ {\isacharparenleft}{\kern0pt}\isavar{a}\ \isactrlbold {\isasymand}\ \isavar{b}{\isacharparenright}{\kern0pt}\ {\isasymlbrace}\isaconst{True}{\isasymrbrace}\ {\isasymLongrightarrow}\ \isaconst{omv}\ \isavar{a}\ {\isasymlbrace}\isaconst{True}{\isasymrbrace}\isasep\isanewline%
}%
\SNIP{Hybrids-Paper-Statements:thm:gma-omv-and-2}{%
\isaconst{omv}\ {\isacharparenleft}{\kern0pt}\isavar{a}\ \isactrlbold {\isasymand}\ \isavar{b}{\isacharparenright}{\kern0pt}\ {\isasymlbrace}\isaconst{True}{\isasymrbrace}\ {\isasymLongrightarrow}\ \isaconst{omv}\ \isavar{b}\ {\isasymlbrace}\isaconst{True}{\isasymrbrace}}%
}%
\SNIP{Hybrids-Paper-Statements:thm:gma-omv-dperN-0}{%
\isakeywordONE{thm}\isamarkupfalse%
\ gma{\isacharunderscore}{\kern0pt}omv{\isacharunderscore}{\kern0pt}dperN%
\isanewline%
}%
\SNIP{Hybrids-Paper-Statements:thm:gma-omv-dperN-1}{%
\isa{\isaconst{omv}\ {\isacharparenleft}{\kern0pt}\isaconst{dper}\ \isaconst{DN}\ \isavar{c}\ \isavar{d}{\isacharparenright}{\kern0pt}\ {\isasymlbrace}\isaconst{True}{\isasymrbrace}\ {\isasymLongrightarrow}\ {\isasymexists}\isabound{n}{\isachardot}{\kern0pt}\ \isaconst{omv}\ {\isacharparenleft}{\kern0pt}\isaconst{cmVal}\ \isavar{c}\ {\isacharparenleft}{\kern0pt}\isactrlbold n\isabound{n}{\isacharparenright}{\kern0pt}{\isacharparenright}{\kern0pt}\ {\isasymlbrace}\isaconst{True}{\isasymrbrace}\ {\isasymand}\ \isaconst{omv}\ {\isacharparenleft}{\kern0pt}\isaconst{cmVal}\ \isavar{d}\ {\isacharparenleft}{\kern0pt}\isactrlbold n\isabound{n}{\isacharparenright}{\kern0pt}{\isacharparenright}{\kern0pt}\ {\isasymlbrace}\isaconst{True}{\isasymrbrace}}%
}%
\SNIP{Hybrids-Paper-Statements:thm:gma-omv-exq-0}{%
\isakeywordONE{thm}\isamarkupfalse%
\ gma{\isacharunderscore}{\kern0pt}omv{\isacharunderscore}{\kern0pt}exq%
\isanewline%
}%
\SNIP{Hybrids-Paper-Statements:thm:gma-omv-exq-1}{%
\isa{\isaconst{omv}\ {\isacharparenleft}{\kern0pt}\isaconst{exq}\ \isavar{b}{\isacharparenright}{\kern0pt}\ {\isasymlbrace}\isaconst{True}{\isasymrbrace}\ {\isasymLongrightarrow}\ {\isasymexists}\isabound{n}{\isachardot}{\kern0pt}\ \isaconst{omv}\ {\isacharparenleft}{\kern0pt}\isaconst{bsub}\ {\isacharparenleft}{\kern0pt}\isactrlbold n\isabound{n}{\isacharparenright}{\kern0pt}\ \isavar{b}{\isacharparenright}{\kern0pt}\ {\isasymlbrace}\isaconst{True}{\isasymrbrace}}%
}%
\SNIP{Hybrids-Paper-Statements:thm:gma-true-cmVal-0}{%
\isakeywordONE{thm}\isamarkupfalse%
\ gma{\isacharunderscore}{\kern0pt}true{\isacharunderscore}{\kern0pt}cmVal%
\isanewline%
}%
\SNIP{Hybrids-Paper-Statements:thm:gma-true-cmVal-1}{%
\isa{{\isasymlbrakk}{\isasymemptyset}\ {\isasymturnstile}\ \isavar{c}\ \isactrlbold N{\isacharsemicolon}{\kern0pt}\ \isaconst{omv}\ {\isacharparenleft}{\kern0pt}\isaconst{cmVal}\ \isavar{c}\ {\isacharparenleft}{\kern0pt}\isactrlbold n\isavar{n}{\isacharparenright}{\kern0pt}{\isacharparenright}{\kern0pt}\ {\isasymlbrace}\isaconst{True}{\isasymrbrace}{\isasymrbrakk}\ {\isasymLongrightarrow}\ {\isasymemptyset}\ {\isasymturnstile}\ \isaconst{cmVal}\ \isavar{c}\ {\isacharparenleft}{\kern0pt}\isactrlbold n\isavar{n}{\isacharparenright}{\kern0pt}}%
}%
\SNIP{Hybrids-Paper-Statements:thm:gma-true-dperN-0}{%
\isakeywordONE{thm}\isamarkupfalse%
\ gma{\isacharunderscore}{\kern0pt}true{\isacharunderscore}{\kern0pt}dperN%
\isanewline%
}%
\SNIP{Hybrids-Paper-Statements:thm:gma-true-dperN-1}{%
\isa{{\isasymlbrakk}{\isasymemptyset}\ {\isasymturnstile}\ \isavar{c}\ \isactrlbold N{\isacharsemicolon}{\kern0pt}\ {\isasymemptyset}\ {\isasymturnstile}\ \isavar{d}\ \isactrlbold N{\isacharsemicolon}{\kern0pt}\ \isaconst{omv}\ {\isacharparenleft}{\kern0pt}\isaconst{dper}\ \isaconst{DN}\ \isavar{c}\ \isavar{d}{\isacharparenright}{\kern0pt}\ {\isasymlbrace}\isaconst{True}{\isasymrbrace}{\isasymrbrakk}\ {\isasymLongrightarrow}\ {\isasymexists}\isabound{n}{\isachardot}{\kern0pt}\ {\isasymemptyset}\ {\isasymturnstile}\ \isaconst{cmVal}\ \isavar{c}\ {\isacharparenleft}{\kern0pt}\isactrlbold n\isabound{n}{\isacharparenright}{\kern0pt}\ {\isasymand}\ {\isasymemptyset}\ {\isasymturnstile}\ \isaconst{cmVal}\ \isavar{d}\ {\isacharparenleft}{\kern0pt}\isactrlbold n\isabound{n}{\isacharparenright}{\kern0pt}}%
}%
\SNIP{Hybrids-Paper-Statements:thm:gma-true-eq-0}{%
\isakeywordONE{thm}\isamarkupfalse%
\ gma{\isacharunderscore}{\kern0pt}true{\isacharunderscore}{\kern0pt}eq%
\isanewline%
}%
\SNIP{Hybrids-Paper-Statements:thm:gma-true-eq-1}{%
\isa{{\isasymlbrakk}{\isasymemptyset}\ {\isasymturnstile}\ \isavar{L}\ \isactrlbold N{\isacharsemicolon}{\kern0pt}\ {\isasymemptyset}\ {\isasymturnstile}\ \isavar{R}\ \isactrlbold N{\isacharsemicolon}{\kern0pt}\ \isaconst{omv}\ {\isacharparenleft}{\kern0pt}\isavar{L}\ \isactrlbold {\isacharequal}{\kern0pt}\ \isavar{R}{\isacharparenright}{\kern0pt}\ {\isasymlbrace}\isaconst{True}{\isasymrbrace}{\isasymrbrakk}\ {\isasymLongrightarrow}\ {\isasymemptyset}\ {\isasymturnstile}\ \isavar{L}\ \isactrlbold {\isacharequal}{\kern0pt}\ \isavar{R}}%
}%
\SNIP{Hybrids-Paper-Statements:thm:gmkC-N-0}{%
\isakeywordONE{thm}\isamarkupfalse%
\ gmkC{\isacharunderscore}{\kern0pt}N%
\isanewline%
}%
\SNIP{Hybrids-Paper-Statements:thm:gmkC-N-1}{%
\isa{{\isasymforall}\isabound{e}{\isasymin}\isaconst{set}\ \isavar{{\isasymrho}}{\isachardot}{\kern0pt}\ \isavar{{\isasymGamma}}\ {\isasymturnstile}\ \isabound{e}\ \isactrlbold N\ {\isasymLongrightarrow}\ \isavar{{\isasymGamma}}\ {\isasymturnstile}\ \isaconst{gmkC}\ \isavar{t}\ \isavar{{\isasymrho}}\ \isactrlbold N}%
}%
\SNIP{Hybrids-Paper-Statements:thm:gmkC-Suc-0}{%
\isakeywordONE{thm}\isamarkupfalse%
\ gmkC{\isacharunderscore}{\kern0pt}Suc%
\isanewline%
}%
\SNIP{Hybrids-Paper-Statements:thm:gmkC-Suc-1}{%
\isa{\isaconst{gmkC}\ {\isacharparenleft}{\kern0pt}\isaconst{gms{\isacharunderscore}{\kern0pt}liftO}\ \isavar{t}{\isacharparenright}{\kern0pt}\ {\isacharparenleft}{\kern0pt}\isavar{x}\ {\isacharhash}{\kern0pt}\ \isavar{{\isasymrho}}{\isacharparenright}{\kern0pt}\ {\isacharequal}{\kern0pt}\ \isaconst{gmkC}\ \isavar{t}\ \isavar{{\isasymrho}}}%
}%
\SNIP{Hybrids-Paper-Statements:thm:gmkC-app-0}{%
\isakeywordONE{thm}\isamarkupfalse%
\ gmkC{\isacharunderscore}{\kern0pt}app%
\isanewline%
}%
\SNIP{Hybrids-Paper-Statements:thm:gmkC-app-1}{%
\isa{\isaconst{gmkC}\ {\isacharparenleft}{\kern0pt}\isaconst{gmsApp}\ \isavar{f}\ \isavar{a}{\isacharparenright}{\kern0pt}\ \isavar{{\isasymrho}}\ {\isacharequal}{\kern0pt}\ \isaconst{cmApp}\ {\isacharparenleft}{\kern0pt}\isaconst{gmkC}\ \isavar{f}\ \isavar{{\isasymrho}}{\isacharparenright}{\kern0pt}\ {\isacharparenleft}{\kern0pt}\isaconst{gmkC}\ \isavar{a}\ \isavar{{\isasymrho}}{\isacharparenright}{\kern0pt}}%
}%
\SNIP{Hybrids-Paper-Statements:thm:gmkC-suc-0}{%
\isakeywordONE{thm}\isamarkupfalse%
\ gmkC{\isacharunderscore}{\kern0pt}suc%
\isanewline%
}%
\SNIP{Hybrids-Paper-Statements:thm:gmkC-suc-1}{%
\isa{\isaconst{gmkC}\ {\isacharparenleft}{\kern0pt}\isaconst{gmsSuc}\ \isavar{a}{\isacharparenright}{\kern0pt}\ \isavar{{\isasymrho}}\ {\isacharequal}{\kern0pt}\ \isaconst{cmApp}\ \isaconst{cmSuc}\ {\isacharparenleft}{\kern0pt}\isaconst{gmkC}\ \isavar{a}\ \isavar{{\isasymrho}}{\isacharparenright}{\kern0pt}}%
}%
\SNIP{Hybrids-Paper-Statements:thm:gmkC-var-0}{%
\isakeywordONE{thm}\isamarkupfalse%
\ gmkC{\isacharunderscore}{\kern0pt}var%
\isanewline%
}%
\SNIP{Hybrids-Paper-Statements:thm:gmkC-var-1}{%
\isa{\isaconst{gmkC}\ {\isacharparenleft}{\kern0pt}\isaconst{gmsV}\ \isavar{i}{\isacharparenright}{\kern0pt}\ \isavar{{\isasymrho}}\ {\isacharequal}{\kern0pt}\ \isaconst{cmLk}\ \isavar{{\isasymrho}}\ \isavar{i}}%
}%
\SNIP{Hybrids-Paper-Statements:thm:gmkC-zero-0}{%
\isakeywordONE{thm}\isamarkupfalse%
\ gmkC{\isacharunderscore}{\kern0pt}zero%
\isanewline%
}%
\SNIP{Hybrids-Paper-Statements:thm:gmkC-zero-1}{%
\isa{\isaconst{gmkC}\ \isaconst{gmsZero}\ \isavar{{\isasymrho}}\ {\isacharequal}{\kern0pt}\ \isaconst{cmNum}\ \isactrlbold {\isadigit{0}}}%
}%
\SNIP{Hybrids-Paper-Statements:thm:gmk-Rel-closed-0}{%
\isakeywordONE{thm}\isamarkupfalse%
\ gmk{\isacharunderscore}{\kern0pt}Rel{\isacharunderscore}{\kern0pt}closed%
\isanewline%
}%
\SNIP{Hybrids-Paper-Statements:thm:gmk-Rel-closed-1}{%
\isa{\isaconst{gmkR{\isachardot}{\kern0pt}gmk{\isacharunderscore}{\kern0pt}Rel}\ \isavar{{\isasymTheta}}\ {\isacharbrackleft}{\kern0pt}{\isacharbrackright}{\kern0pt}\ \isaconst{gmsV}\ {\isacharbrackleft}{\kern0pt}{\isacharbrackright}{\kern0pt}\ \isaconst{gmsV}\ {\isacharbrackleft}{\kern0pt}{\isacharbrackright}{\kern0pt}}%
}%
\SNIP{Hybrids-Paper-Statements:thm:gmk-bot-0}{%
\isakeywordONE{thm}\isamarkupfalse%
\ gmk{\isacharunderscore}{\kern0pt}bot%
\isanewline%
}%
\SNIP{Hybrids-Paper-Statements:thm:gmk-bot-1}{%
\isa{{\isasymemptyset}\ {\isasymturnstile}\ \isactrlbold S\ \isactrlbold {\isadigit{0}}\ \isactrlbold {\isacharequal}{\kern0pt}\ \isactrlbold {\isadigit{0}}\ {\isasymLongrightarrow}\ \isaconst{False}}%
}%
\SNIP{Hybrids-Paper-Statements:thm:gmk-closed-ElEq-0}{%
\isakeywordONE{thm}\isamarkupfalse%
\ gmk{\isacharunderscore}{\kern0pt}closed{\isacharunderscore}{\kern0pt}ElEq%
\isanewline%
}%
\SNIP{Hybrids-Paper-Statements:thm:gmk-closed-ElEq-1}{%
\isa{\isaconst{gml{\isacharunderscore}{\kern0pt}derP}\ {\isacharparenleft}{\kern0pt}\isaconst{JElEq}\ {\isacharbrackleft}{\kern0pt}{\isacharbrackright}{\kern0pt}\ \isavar{a}\ \isavar{b}\ \isavar{A}{\isacharparenright}{\kern0pt}\ {\isasymLongrightarrow}\ {\isasymemptyset}\ {\isasymturnstile}\ \isaconst{gmk{\isacharunderscore}{\kern0pt}per}\ {\isacharparenleft}{\kern0pt}\isaconst{gms{\isacharunderscore}{\kern0pt}erT}\ \isavar{A}{\isacharparenright}{\kern0pt}\ \isaconst{gmsV}\ {\isacharbrackleft}{\kern0pt}{\isacharbrackright}{\kern0pt}\ {\isacharparenleft}{\kern0pt}\isaconst{gmkC}\ {\isacharparenleft}{\kern0pt}\isaconst{gms{\isacharunderscore}{\kern0pt}erO}\ \isavar{a}{\isacharparenright}{\kern0pt}\ {\isacharbrackleft}{\kern0pt}{\isacharbrackright}{\kern0pt}{\isacharparenright}{\kern0pt}\ {\isacharparenleft}{\kern0pt}\isaconst{gmkC}\ {\isacharparenleft}{\kern0pt}\isaconst{gms{\isacharunderscore}{\kern0pt}erO}\ \isavar{b}{\isacharparenright}{\kern0pt}\ {\isacharbrackleft}{\kern0pt}{\isacharbrackright}{\kern0pt}{\isacharparenright}{\kern0pt}}%
}%
\SNIP{Hybrids-Paper-Statements:thm:gmk-codeval-N2-0}{%
\isakeywordONE{thm}\isamarkupfalse%
\ gmk{\isacharunderscore}{\kern0pt}codeval{\isacharunderscore}{\kern0pt}N{\isadigit{2}}%
\isanewline%
}%
\SNIP{Hybrids-Paper-Statements:thm:gmk-codeval-N2-1}{%
\isa{{\isasymemptyset}\ {\isasymturnstile}\ \isaconst{dper}\ \isaconst{DN}\ \isavar{c}\ \isavar{d}\ {\isasymLongrightarrow}\ {\isasymexists}\isabound{n}{\isachardot}{\kern0pt}\ {\isasymemptyset}\ {\isasymturnstile}\ \isaconst{cmVal}\ \isavar{c}\ {\isacharparenleft}{\kern0pt}\isactrlbold n\isabound{n}{\isacharparenright}{\kern0pt}\ {\isasymand}\ {\isasymemptyset}\ {\isasymturnstile}\ \isaconst{cmVal}\ \isavar{d}\ {\isacharparenleft}{\kern0pt}\isactrlbold n\isabound{n}{\isacharparenright}{\kern0pt}}%
}%
\SNIP{Hybrids-Paper-Statements:thm:gmk-codeval-N-eq-0}{%
\isakeywordONE{thm}\isamarkupfalse%
\ gmk{\isacharunderscore}{\kern0pt}codeval{\isacharunderscore}{\kern0pt}N{\isacharunderscore}{\kern0pt}eq%
\isanewline%
}%
\SNIP{Hybrids-Paper-Statements:thm:gmk-codeval-N-eq-1}{%
\isa{\isaconst{gml{\isacharunderscore}{\kern0pt}derP}\ {\isacharparenleft}{\kern0pt}\isaconst{JElEq}\ {\isacharbrackleft}{\kern0pt}{\isacharbrackright}{\kern0pt}\ \isavar{a}\ \isavar{b}\ \isaconst{gmlNat}{\isacharparenright}{\kern0pt}\ {\isasymLongrightarrow}\ {\isasymexists}\isabound{n}{\isachardot}{\kern0pt}\ {\isasymemptyset}\ {\isasymturnstile}\ \isaconst{cmVal}\ {\isacharparenleft}{\kern0pt}\isaconst{gmkC}\ {\isacharparenleft}{\kern0pt}\isaconst{gms{\isacharunderscore}{\kern0pt}erO}\ \isavar{a}{\isacharparenright}{\kern0pt}\ {\isacharbrackleft}{\kern0pt}{\isacharbrackright}{\kern0pt}{\isacharparenright}{\kern0pt}\ {\isacharparenleft}{\kern0pt}\isactrlbold n\isabound{n}{\isacharparenright}{\kern0pt}\ {\isasymand}\ {\isasymemptyset}\ {\isasymturnstile}\ \isaconst{cmVal}\ {\isacharparenleft}{\kern0pt}\isaconst{gmkC}\ {\isacharparenleft}{\kern0pt}\isaconst{gms{\isacharunderscore}{\kern0pt}erO}\ \isavar{b}{\isacharparenright}{\kern0pt}\ {\isacharbrackleft}{\kern0pt}{\isacharbrackright}{\kern0pt}{\isacharparenright}{\kern0pt}\ {\isacharparenleft}{\kern0pt}\isactrlbold n\isabound{n}{\isacharparenright}{\kern0pt}}%
}%
\SNIP{Hybrids-Paper-Statements:thm:gpg-ctl-T-val-0}{%
\isakeywordONE{thm}\isamarkupfalse%
\ gpg{\isacharunderscore}{\kern0pt}ctl{\isacharunderscore}{\kern0pt}T{\isacharunderscore}{\kern0pt}val%
\isanewline%
}%
\SNIP{Hybrids-Paper-Statements:thm:gpg-ctl-T-val-1}{%
\isa{{\isasymemptyset}\ {\isasymturnstile}\ \isaconst{cmVal}\ {\isacharparenleft}{\kern0pt}\isaconst{gmkC}\ {\isacharparenleft}{\kern0pt}\isaconst{gms{\isacharunderscore}{\kern0pt}erO}\ \isaconst{gpg{\isacharunderscore}{\kern0pt}ctl{\isacharunderscore}{\kern0pt}T}{\isacharparenright}{\kern0pt}\ {\isacharbrackleft}{\kern0pt}{\isacharbrackright}{\kern0pt}{\isacharparenright}{\kern0pt}\ {\isacharparenleft}{\kern0pt}\isactrlbold S\ {\isacharparenleft}{\kern0pt}\isactrlbold S\ \isactrlbold {\isadigit{0}}{\isacharparenright}{\kern0pt}{\isacharparenright}{\kern0pt}}%
}%
\SNIP{Hybrids-Paper-Statements:thm:gpg-ctl-no-el-nonpos-cod-0}{%
\isakeywordONE{thm}\isamarkupfalse%
\ gpg{\isacharunderscore}{\kern0pt}ctl{\isacharunderscore}{\kern0pt}no{\isacharunderscore}{\kern0pt}el{\isacharunderscore}{\kern0pt}nonpos{\isacharunderscore}{\kern0pt}cod%
\isanewline%
}%
\SNIP{Hybrids-Paper-Statements:thm:gpg-ctl-no-el-nonpos-cod-1}{%
\isa{{\isasymnot}\ \isaconst{gml{\isacharunderscore}{\kern0pt}derP}\ {\isacharparenleft}{\kern0pt}\isaconst{JTy}\ {\isacharbrackleft}{\kern0pt}{\isacharbrackright}{\kern0pt}\ {\isacharparenleft}{\kern0pt}\isaconst{gmlSig}\ \isaconst{gmlNat}\ \isaconst{gpg{\isacharunderscore}{\kern0pt}ctl{\isacharunderscore}{\kern0pt}PiF}{\isacharparenright}{\kern0pt}{\isacharparenright}{\kern0pt}}%
}%
\SNIP{Hybrids-Paper-Statements:thm:gpg-ctl-vctx-functional-not-0}{%
\isakeywordONE{thm}\isamarkupfalse%
\ gpg{\isacharunderscore}{\kern0pt}ctl{\isacharunderscore}{\kern0pt}vctx{\isacharunderscore}{\kern0pt}functional{\isacharunderscore}{\kern0pt}not%
\isanewline%
}%
\SNIP{Hybrids-Paper-Statements:thm:gpg-ctl-vctx-functional-not-1}{%
\isa{{\isasymnot}\ \isaconst{gmk{\isacharunderscore}{\kern0pt}vctx}\ {\isacharbrackleft}{\kern0pt}\isaconst{gpg{\isacharunderscore}{\kern0pt}ctl{\isacharunderscore}{\kern0pt}PiF}{\isacharbrackright}{\kern0pt}}%
}%
\SNIP{Hybrids-Paper-Statements:thm:gpg-fin-neq-rga-0}{%
\isakeywordONE{thm}\isamarkupfalse%
\ gpg{\isacharunderscore}{\kern0pt}fin{\isacharunderscore}{\kern0pt}neq{\isacharunderscore}{\kern0pt}rga%
\isanewline%
}%
\SNIP{Hybrids-Paper-Statements:thm:gpg-fin-neq-rga-1}{%
\isa{{\isasymnot}\ \isaconst{gml{\isacharunderscore}{\kern0pt}der{\isacharunderscore}{\kern0pt}fin}\ {\isacharparenleft}{\kern0pt}\isaconst{JElEq}\ {\isacharbrackleft}{\kern0pt}{\isacharbrackright}{\kern0pt}\ {\isacharparenleft}{\kern0pt}\isaconst{gmlFinEl}\ {\isadigit{2}}\ {\isadigit{0}}{\isacharparenright}{\kern0pt}\ {\isacharparenleft}{\kern0pt}\isaconst{gmlFinEl}\ {\isadigit{2}}\ {\isadigit{1}}{\isacharparenright}{\kern0pt}\ {\isacharparenleft}{\kern0pt}\isaconst{gmlFin}\ {\isadigit{2}}{\isacharparenright}{\kern0pt}{\isacharparenright}{\kern0pt}}%
}%
\SNIP{Hybrids-Paper-Statements:thm:gpg-hf-rel-consistent-rga-0}{%
\isakeywordONE{thm}\isamarkupfalse%
\ gpg{\isacharunderscore}{\kern0pt}hf{\isacharunderscore}{\kern0pt}rel{\isacharunderscore}{\kern0pt}consistent{\isacharunderscore}{\kern0pt}rga%
\isanewline%
}%
\SNIP{Hybrids-Paper-Statements:thm:gpg-hf-rel-consistent-rga-1}{%
\isa{{\isasymlbrakk}\isaconst{gzf{\isacharunderscore}{\kern0pt}le}\ \isavar{gp}\ {\isacharbraceleft}{\kern0pt}\isaconst{PNind}{\isacharcomma}{\kern0pt}\ \isaconst{PFound}{\isacharbraceright}{\kern0pt}{\isacharsemicolon}{\kern0pt}\ \isaconst{gzf{\isacharunderscore}{\kern0pt}ent}\ \isavar{gp}\ {\isacharbraceleft}{\kern0pt}{\isacharbar}{\kern0pt}{\isacharbar}{\kern0pt}{\isacharbraceright}{\kern0pt}\ {\isacharparenleft}{\kern0pt}\isactrlbold {\isadigit{0}}\ \isactrlbold {\isacharequal}{\kern0pt}\ \isactrlbold {\isadigit{1}}{\isacharparenright}{\kern0pt}{\isasymrbrakk}\ {\isasymLongrightarrow}\ {\isasymemptyset}\ {\isasymturnstile}\ \isactrlbold {\isadigit{0}}\ \isactrlbold {\isacharequal}{\kern0pt}\ \isactrlbold {\isadigit{1}}}%
}%
\SNIP{Hybrids-Paper-Statements:thm:gpg-num-eq-rga-0}{%
\isakeywordONE{thm}\isamarkupfalse%
\ gpg{\isacharunderscore}{\kern0pt}num{\isacharunderscore}{\kern0pt}eq{\isacharunderscore}{\kern0pt}rga%
\isanewline%
}%
\SNIP{Hybrids-Paper-Statements:thm:gpg-num-eq-rga-1}{%
\isa{{\isasymemptyset}\ {\isasymturnstile}\ \isactrlbold n\isavar{a}\ \isactrlbold {\isacharequal}{\kern0pt}\ \isactrlbold n\isavar{b}\ {\isasymLongrightarrow}\ \isavar{a}\ {\isacharequal}{\kern0pt}\ \isavar{b}}%
}%
\SNIP{Hybrids-Paper-Statements:thm:gpg-rimp-not-rga-0}{%
\isakeywordONE{thm}\isamarkupfalse%
\ gpg{\isacharunderscore}{\kern0pt}rimp{\isacharunderscore}{\kern0pt}not{\isacharunderscore}{\kern0pt}rga%
\isanewline%
}%
\SNIP{Hybrids-Paper-Statements:thm:gpg-rimp-not-rga-1}{%
\isa{{\isasymnot}\ \isaconst{gpg{\isacharunderscore}{\kern0pt}rimp}\ {\isacharparenleft}{\kern0pt}{\isasymturnstile}{\isacharparenright}{\kern0pt}\ \isavar{imp{\isadigit{2}}{\isachardot}{\kern0pt}{\isadigit{0}}}}%
}%
\SNIP{Hybrids-Paper-Statements:thm:gpg-val-unique-rga-0}{%
\isakeywordONE{thm}\isamarkupfalse%
\ gpg{\isacharunderscore}{\kern0pt}val{\isacharunderscore}{\kern0pt}unique{\isacharunderscore}{\kern0pt}rga%
\isanewline%
}%
\SNIP{Hybrids-Paper-Statements:thm:gpg-val-unique-rga-1}{%
\isa{{\isasymlbrakk}{\isasymemptyset}\ {\isasymturnstile}\ \isavar{c}\ \isactrlbold N{\isacharsemicolon}{\kern0pt}\ {\isasymemptyset}\ {\isasymturnstile}\ \isaconst{cmVal}\ \isavar{c}\ {\isacharparenleft}{\kern0pt}\isactrlbold n\isavar{a}{\isacharparenright}{\kern0pt}{\isacharsemicolon}{\kern0pt}\ {\isasymemptyset}\ {\isasymturnstile}\ \isaconst{cmVal}\ \isavar{c}\ {\isacharparenleft}{\kern0pt}\isactrlbold n\isavar{b}{\isacharparenright}{\kern0pt}{\isasymrbrakk}\ {\isasymLongrightarrow}\ \isavar{a}\ {\isacharequal}{\kern0pt}\ \isavar{b}}%
}%
\SNIP{Hybrids-Paper-Statements:thm:grk-rim-host-0}{%
\isakeywordONE{thm}\isamarkupfalse%
\ grk{\isacharunderscore}{\kern0pt}rim{\isacharunderscore}{\kern0pt}host%
\isanewline%
}%
\SNIP{Hybrids-Paper-Statements:thm:grk-rim-host-1}{%
\isa{\isaconst{rim{\isacharunderscore}{\kern0pt}host}\ {\isacharparenleft}{\kern0pt}\isaconst{wftx}\ \isaconst{grk{\isacharunderscore}{\kern0pt}E}{\isacharparenright}{\kern0pt}\ {\isacharparenleft}{\kern0pt}\isaconst{hstepx}\ \isaconst{grk{\isacharunderscore}{\kern0pt}E}{\isacharparenright}{\kern0pt}\ \isaconst{grk{\isacharunderscore}{\kern0pt}ent}\ {\isacharparenleft}{\kern0pt}{\isasymlambda}{\isacharunderscore}{\kern0pt}{\isachardot}{\kern0pt}\ \isaconst{True}{\isacharparenright}{\kern0pt}\ \isaconst{grk{\isacharunderscore}{\kern0pt}imp}}%
}%
\SNIP{Hybrids-Paper-Statements:thm:gtg-hf-true-0}{%
\isakeywordONE{thm}\isamarkupfalse%
\ gtg{\isacharunderscore}{\kern0pt}hf{\isacharunderscore}{\kern0pt}true%
\isanewline%
}%
\SNIP{Hybrids-Paper-Statements:thm:gtg-hf-true-1}{%
\isa{{\isasymlbrakk}\isaconst{PInf}\ {\isasymnotin}\ \isavar{gp}{\isacharsemicolon}{\kern0pt}\ \isaconst{gzf{\isacharunderscore}{\kern0pt}ent}\ \isavar{gp}\ {\isacharbraceleft}{\kern0pt}{\isacharbar}{\kern0pt}{\isacharbar}{\kern0pt}{\isacharbraceright}{\kern0pt}\ \isavar{c}{\isasymrbrakk}\ {\isasymLongrightarrow}\ \isaconst{gzf{\isacharunderscore}{\kern0pt}eval{\isachardot}{\kern0pt}gzv}\ \isaconst{hmem}\ \isaconst{hemp}\ \isaconst{hpair}\ \isaconst{huni}\ \isaconst{hpow}\ \isaconst{hrep}\ \isaconst{hsep}\ {\isadigit{0}}\ \isaconst{hch}\ \isavar{{\isasymrho}}\ \isavar{c}\ {\isacharparenleft}{\kern0pt}\isaconst{VN}\ {\isasymlbrace}\isaconst{True}{\isasymrbrace}{\isacharparenright}{\kern0pt}}%
}%
\SNIP{Hybrids-Paper-Statements:thm:gtg-uZ-uZF-0}{%
\isakeywordONE{thm}\isamarkupfalse%
\ gtg{\isacharunderscore}{\kern0pt}uZ{\isacharunderscore}{\kern0pt}uZF%
\isanewline%
}%
\SNIP{Hybrids-Paper-Statements:thm:gtg-uZ-uZF-1}{%
\isa{\isaconst{gzf{\isacharunderscore}{\kern0pt}frm{\isachardot}{\kern0pt}gml{\isacharunderscore}{\kern0pt}psat}\ \isaconst{hmem}\ \isavar{{\isasymeta}}\ \isaconst{gml{\isacharunderscore}{\kern0pt}uZ}\ \isaconst{True}\ {\isasymLongrightarrow}\ \isaconst{gzf{\isacharunderscore}{\kern0pt}frm{\isachardot}{\kern0pt}gml{\isacharunderscore}{\kern0pt}psat}\ \isaconst{hmem}\ \isavar{{\isasymeta}}\ \isaconst{gml{\isacharunderscore}{\kern0pt}uZF}\ \isaconst{True}}%
}%
\SNIP{Hybrids-Paper-Statements:thm:gtgc-accept-of-mem-0}{%
\isakeywordONE{thm}\isamarkupfalse%
\ gtgc{\isacharunderscore}{\kern0pt}accept{\isacharunderscore}{\kern0pt}of{\isacharunderscore}{\kern0pt}mem%
\isanewline%
}%
\SNIP{Hybrids-Paper-Statements:thm:gtgc-accept-of-mem-1}{%
\isa{{\isasymlbrakk}\isaconst{prf{\isacharunderscore}{\kern0pt}derives{\isachardot}{\kern0pt}valid}\ {\isacharparenleft}{\kern0pt}\isaconst{cz{\isacharunderscore}{\kern0pt}DR}\ {\isacharparenleft}{\kern0pt}\isaconst{gtgc{\isacharunderscore}{\kern0pt}rel}\ \isavar{Ps}{\isacharparenright}{\kern0pt}{\isacharparenright}{\kern0pt}\ \isavar{Q}{\isacharsemicolon}{\kern0pt}\ \isavar{Q}\ {\isasymC}{\isasymlbrakk}{\isacharbraceleft}{\kern0pt}{\isacharbar}{\kern0pt}{\isacharbar}{\kern0pt}{\isacharbraceright}{\kern0pt}\ {\isasymturnstile}\ \isavar{c}{\isasymrbrakk}{\isacharsemicolon}{\kern0pt}\ \isaconst{cz{\isacharunderscore}{\kern0pt}ngd}\ {\isacharbraceleft}{\kern0pt}{\isacharbar}{\kern0pt}{\isacharbar}{\kern0pt}{\isacharbraceright}{\kern0pt}\ \isavar{c}{\isasymrbrakk}\ {\isasymLongrightarrow}\ {\isasymexists}\isabound{L}{\isachardot}{\kern0pt}\ {\isasymemptyset}\ {\isasymturnstile}\ \isaconst{iChkD}\ {\isacharparenleft}{\kern0pt}\isaconst{drvChkIdxG}\ {\isacharparenleft}{\kern0pt}\isaconst{gtgc{\isacharunderscore}{\kern0pt}tbl}\ \isavar{Ps}{\isacharparenright}{\kern0pt}{\isacharparenright}{\kern0pt}\ {\isacharparenleft}{\kern0pt}\isactrlbold n\isabound{L}{\isacharparenright}{\kern0pt}\ {\isacharparenleft}{\kern0pt}\isactrlbold n{\isasymlbrace}\isavar{c}{\isasymrbrace}{\isacharparenright}{\kern0pt}}%
}%
\SNIP{Hybrids-Paper-Statements:thm:gtgc-crows-0}{%
\isakeywordONE{thm}\isamarkupfalse%
\ gtgc{\isacharunderscore}{\kern0pt}crows%
\isanewline%
}%
\SNIP{Hybrids-Paper-Statements:thm:gtgc-crows-1}{%
\isa{\isaconst{crows}\ {\isacharparenleft}{\kern0pt}\isaconst{gtgc{\isacharunderscore}{\kern0pt}tbl}\ \isavar{Ps}{\isacharparenright}{\kern0pt}\ {\isacharparenleft}{\kern0pt}\isaconst{gtgc{\isacharunderscore}{\kern0pt}rel}\ \isavar{Ps}{\isacharparenright}{\kern0pt}}%
}%
\SNIP{Hybrids-Paper-Statements:thm:gtgc-tbl-Nil-0}{%
\isakeywordONE{thm}\isamarkupfalse%
\ gtgc{\isacharunderscore}{\kern0pt}tbl{\isacharunderscore}{\kern0pt}Nil%
\isanewline%
}%
\SNIP{Hybrids-Paper-Statements:thm:gtgc-tbl-Nil-1}{%
\isa{\isaconst{gtgc{\isacharunderscore}{\kern0pt}tbl}\ {\isacharbrackleft}{\kern0pt}{\isacharbrackright}{\kern0pt}\ {\isacharequal}{\kern0pt}\ \isaconst{cz{\isacharunderscore}{\kern0pt}tblZFCS}}%
}%
\SNIP{Hybrids-Paper-Statements:thm:gxh-tc-transfer-0}{%
\isakeywordONE{thm}\isamarkupfalse%
\ gxh{\isacharunderscore}{\kern0pt}tc{\isacharunderscore}{\kern0pt}transfer%
\isanewline%
}%
\SNIP{Hybrids-Paper-Statements:thm:gxh-tc-transfer-1}{%
\isa{{\isasymlbrakk}\isaconst{PSati}\ {\isasymin}\ \isavar{gp}{\isacharsemicolon}{\kern0pt}\ \isaconst{PInf}\ {\isasymin}\ \isavar{gp}{\isacharsemicolon}{\kern0pt}\ \isaconst{PFound}\ {\isasymin}\ \isavar{gp}{\isacharsemicolon}{\kern0pt}\ \isaconst{gxh{\isacharunderscore}{\kern0pt}incons}\ {\isacharparenleft}{\kern0pt}{\isasymlambda}\isabound{c}{\isachardot}{\kern0pt}\ \isaconst{zf{\isacharunderscore}{\kern0pt}syntax{\isachardot}{\kern0pt}zf{\isacharunderscore}{\kern0pt}axiom}\ {\isasymlbrace}\isaconst{roNot}{\isasymrbrace}\ {\isasymlbrace}\isaconst{roOr}{\isasymrbrace}\ {\isasymlbrace}\isaconst{roEq}{\isasymrbrace}\ {\isadigit{1}}{\isadigit{0}}\ {\isadigit{1}}{\isadigit{1}}\ \isavar{wac}\ \isabound{c}\ {\isasymor}\ \isaconst{tcAx}\ \isabound{c}{\isacharparenright}{\kern0pt}\ {\isacharbraceleft}{\kern0pt}{\isadigit{2}}{\isadigit{4}}{\isacharbraceright}{\kern0pt}\ {\isacharparenleft}{\kern0pt}{\isasymlambda}{\isacharunderscore}{\kern0pt}{\isachardot}{\kern0pt}\ {\isadigit{2}}{\isacharparenright}{\kern0pt}{\isasymrbrakk}\ {\isasymLongrightarrow}\ {\isasymexists}\isabound{Q}{\isachardot}{\kern0pt}\ \isaconst{prf{\isacharunderscore}{\kern0pt}derives{\isachardot}{\kern0pt}proves}\ {\isacharparenleft}{\kern0pt}\isaconst{gzf{\isacharunderscore}{\kern0pt}derives}\ \isavar{gp}{\isacharparenright}{\kern0pt}\ \isabound{Q}\ {\isacharbraceleft}{\kern0pt}{\isacharbar}{\kern0pt}{\isacharbar}{\kern0pt}{\isacharbraceright}{\kern0pt}\ {\isacharparenleft}{\kern0pt}\isactrlbold {\isadigit{0}}\ \isactrlbold {\isacharequal}{\kern0pt}\ \isactrlbold {\isadigit{1}}{\isacharparenright}{\kern0pt}}%
}%
\SNIP{Hybrids-Paper-Statements:thm:gxh-tu-transfer-0}{%
\isakeywordONE{thm}\isamarkupfalse%
\ gxh{\isacharunderscore}{\kern0pt}tu{\isacharunderscore}{\kern0pt}transfer%
\isanewline%
}%
\SNIP{Hybrids-Paper-Statements:thm:gxh-tu-transfer-1}{%
\isa{{\isasymlbrakk}\isaconst{PSati}\ {\isasymin}\ \isavar{gp}{\isacharsemicolon}{\kern0pt}\ \isaconst{PInf}\ {\isasymin}\ \isavar{gp}{\isacharsemicolon}{\kern0pt}\ \isaconst{PFound}\ {\isasymin}\ \isavar{gp}{\isacharsemicolon}{\kern0pt}\ \isaconst{gxh{\isacharunderscore}{\kern0pt}incons}\ {\isacharparenleft}{\kern0pt}{\isasymlambda}\isabound{c}{\isachardot}{\kern0pt}\ \isaconst{zf{\isacharunderscore}{\kern0pt}syntax{\isachardot}{\kern0pt}zf{\isacharunderscore}{\kern0pt}axiom}\ {\isasymlbrace}\isaconst{roNot}{\isasymrbrace}\ {\isasymlbrace}\isaconst{roOr}{\isasymrbrace}\ {\isasymlbrace}\isaconst{roEq}{\isasymrbrace}\ {\isadigit{1}}{\isadigit{0}}\ {\isadigit{1}}{\isadigit{1}}\ \isavar{wac}\ \isabound{c}\ {\isasymor}\ \isaconst{tuAx}\ \isabound{c}{\isacharparenright}{\kern0pt}\ {\isacharbraceleft}{\kern0pt}{\isadigit{2}}{\isadigit{5}}{\isacharbraceright}{\kern0pt}\ {\isacharparenleft}{\kern0pt}{\isasymlambda}{\isacharunderscore}{\kern0pt}{\isachardot}{\kern0pt}\ {\isadigit{1}}{\isacharparenright}{\kern0pt}{\isasymrbrakk}\ {\isasymLongrightarrow}\ {\isasymexists}\isabound{Q}{\isachardot}{\kern0pt}\ \isaconst{prf{\isacharunderscore}{\kern0pt}derives{\isachardot}{\kern0pt}proves}\ {\isacharparenleft}{\kern0pt}\isaconst{gzf{\isacharunderscore}{\kern0pt}derives}\ \isavar{gp}{\isacharparenright}{\kern0pt}\ \isabound{Q}\ {\isacharbraceleft}{\kern0pt}{\isacharbar}{\kern0pt}{\isacharbar}{\kern0pt}{\isacharbraceright}{\kern0pt}\ {\isacharparenleft}{\kern0pt}\isactrlbold {\isadigit{0}}\ \isactrlbold {\isacharequal}{\kern0pt}\ \isactrlbold {\isadigit{1}}{\isacharparenright}{\kern0pt}}%
}%
\SNIP{Hybrids-Paper-Statements:thm:gz-dI-rga-0}{%
\isakeywordONE{thm}\isamarkupfalse%
\ gz{\isacharunderscore}{\kern0pt}dI{\isacharunderscore}{\kern0pt}rga%
\isanewline%
}%
\SNIP{Hybrids-Paper-Statements:thm:gz-dI-rga-1}{%
\isa{\isavar{P}\ {\isasymD}{\isasymlbrakk}\isavar{{\isasymGamma}}\ {\isasymturnstile}\ \isavar{cc}{\isasymrbrakk}\ {\isasymLongrightarrow}\ \isaconst{gzf{\isacharunderscore}{\kern0pt}derives}\ \isavar{gp}\ \isavar{P}\ \isavar{{\isasymGamma}}\ \isavar{cc}}%
}%
\SNIP{Hybrids-Paper-Statements:thm:gze-ir-sub1-0}{%
\isakeywordONE{thm}\isamarkupfalse%
\ gze{\isacharunderscore}{\kern0pt}ir{\isacharunderscore}{\kern0pt}sub{\isadigit{1}}%
\isanewline%
}%
\SNIP{Hybrids-Paper-Statements:thm:gze-ir-sub1-1}{%
\isa{{\isasymlbrakk}\isaconst{prf{\isacharunderscore}{\kern0pt}derives{\isachardot}{\kern0pt}entails}\ {\isacharparenleft}{\kern0pt}\isaconst{gzf{\isacharunderscore}{\kern0pt}derives}\ \isavar{gp}{\isacharparenright}{\kern0pt}\ \isavar{{\isasymGamma}}\ \isavar{c}{\isacharsemicolon}{\kern0pt}\ \isaconst{wfcW}\ {\isacharparenleft}{\kern0pt}\isaconst{wftx}\ \isaconst{gzE}{\isacharparenright}{\kern0pt}\ \isavar{{\isasymGamma}}{\isacharsemicolon}{\kern0pt}\ \isaconst{wftx}\ \isaconst{gzE}\ \isavar{s}{\isacharsemicolon}{\kern0pt}\ \isaconst{wftx}\ \isaconst{gzE}\ \isavar{c}{\isasymrbrakk}\ {\isasymLongrightarrow}\ \isaconst{prf{\isacharunderscore}{\kern0pt}derives{\isachardot}{\kern0pt}entails}\ {\isacharparenleft}{\kern0pt}\isaconst{gzf{\isacharunderscore}{\kern0pt}derives}\ \isavar{gp}{\isacharparenright}{\kern0pt}\ {\isacharparenleft}{\kern0pt}{\isacharbrackleft}{\kern0pt}\isavar{v}{\isasymZpinj}\isavar{s}{\isacharbrackright}{\kern0pt}\isavar{{\isasymGamma}}{\isacharparenright}{\kern0pt}\ {\isacharparenleft}{\kern0pt}{\isacharbrackleft}{\kern0pt}\isavar{v}{\isasymZpinj}\isavar{s}{\isacharbrackright}{\kern0pt}\isavar{c}{\isacharparenright}{\kern0pt}}%
}%
\SNIP{Hybrids-Paper-Statements:thm:gzf-byI-0}{%
\isakeywordONE{thm}\isamarkupfalse%
\ gzf{\isacharunderscore}{\kern0pt}byI%
\isanewline%
}%
\SNIP{Hybrids-Paper-Statements:thm:gzf-byI-1}{%
\isa{{\isasymlbrakk}{\isasymAnd}\isabound{j}{\isachardot}{\kern0pt}\ \isabound{j}\ {\isasymin}\ \isaconst{set}\ \isavar{Js}\ {\isasymLongrightarrow}\ \isaconst{prf{\isacharunderscore}{\kern0pt}derives{\isachardot}{\kern0pt}entails}\ {\isacharparenleft}{\kern0pt}\isaconst{gzf{\isacharunderscore}{\kern0pt}derives}\ \isavar{gp}{\isacharparenright}{\kern0pt}\ {\isacharparenleft}{\kern0pt}\isaconst{fst}\ \isabound{j}{\isacharparenright}{\kern0pt}\ {\isacharparenleft}{\kern0pt}\isaconst{snd}\ \isabound{j}{\isacharparenright}{\kern0pt}{\isacharsemicolon}{\kern0pt}\ {\isasymAnd}\isabound{P}{\isachardot}{\kern0pt}\ \isaconst{set}\ \isavar{Js}\ {\isasymsubseteq}\ \isaconst{set}\ \isabound{P}\ {\isasymLongrightarrow}\ \isaconst{gzf{\isacharunderscore}{\kern0pt}derives}\ \isavar{gp}\ \isabound{P}\ \isavar{{\isasymGamma}}\ \isavar{c}{\isasymrbrakk}\ {\isasymLongrightarrow}\ \isaconst{prf{\isacharunderscore}{\kern0pt}derives{\isachardot}{\kern0pt}entails}\ {\isacharparenleft}{\kern0pt}\isaconst{gzf{\isacharunderscore}{\kern0pt}derives}\ \isavar{gp}{\isacharparenright}{\kern0pt}\ \isavar{{\isasymGamma}}\ \isavar{c}}%
}%
\SNIP{Hybrids-Paper-Statements:thm:gzf-ent-entails-0}{%
\isakeywordONE{thm}\isamarkupfalse%
\ gzf{\isacharunderscore}{\kern0pt}ent{\isacharunderscore}{\kern0pt}entails%
\isanewline%
}%
\SNIP{Hybrids-Paper-Statements:thm:gzf-ent-entails-1}{%
\isa{\isaconst{gzf{\isacharunderscore}{\kern0pt}ent}\ \isavar{gp}\ \isavar{{\isasymGamma}}\ \isavar{cc}\ {\isasymLongrightarrow}\ \isaconst{prf{\isacharunderscore}{\kern0pt}derives{\isachardot}{\kern0pt}entails}\ {\isacharparenleft}{\kern0pt}\isaconst{gzf{\isacharunderscore}{\kern0pt}derives}\ \isavar{gp}{\isacharparenright}{\kern0pt}\ \isavar{{\isasymGamma}}\ \isavar{cc}}%
}%
\SNIP{Hybrids-Paper-Statements:thm:gzf-fin-arith-true-0}{%
\isakeywordONE{thm}\isamarkupfalse%
\ gzf{\isacharunderscore}{\kern0pt}fin{\isacharunderscore}{\kern0pt}arith{\isacharunderscore}{\kern0pt}true%
\isanewline%
}%
\SNIP{Hybrids-Paper-Statements:thm:gzf-fin-arith-true-1}{%
\isa{{\isasymlbrakk}\isaconst{PInf}\ {\isasymnotin}\ \isavar{gp}{\isacharsemicolon}{\kern0pt}\ \isaconst{gzf{\isacharunderscore}{\kern0pt}ent}\ \isavar{gp}\ {\isacharbraceleft}{\kern0pt}{\isacharbar}{\kern0pt}{\isacharbar}{\kern0pt}{\isacharbraceright}{\kern0pt}\ \isavar{c}{\isacharsemicolon}{\kern0pt}\ \isaconst{wft}\ \isavar{c}{\isacharsemicolon}{\kern0pt}\ \isaconst{Syntax{\isacharunderscore}{\kern0pt}Term{\isachardot}{\kern0pt}closed}\ \isavar{c}{\isasymrbrakk}\ {\isasymLongrightarrow}\ \isaconst{omv}\ \isavar{c}\ {\isasymlbrace}\isaconst{True}{\isasymrbrace}}%
}%
\SNIP{Hybrids-Paper-Statements:thm:gzf-valid-0}{%
\isakeywordONE{thm}\isamarkupfalse%
\ gzf{\isacharunderscore}{\kern0pt}valid%
\isanewline%
}%
\SNIP{Hybrids-Paper-Statements:thm:gzf-valid-1}{%
\isa{{\isasymlbrakk}\isaconst{prf{\isacharunderscore}{\kern0pt}derives{\isachardot}{\kern0pt}valid}\ {\isacharparenleft}{\kern0pt}\isaconst{gzf{\isacharunderscore}{\kern0pt}derives}\ \isavar{gp}{\isacharparenright}{\kern0pt}\ \isavar{P}{\isacharsemicolon}{\kern0pt}\ \isavar{P}\ {\isasymC}{\isasymlbrakk}\isavar{G}\ {\isasymturnstile}\ \isavar{d}{\isasymrbrakk}{\isasymrbrakk}\ {\isasymLongrightarrow}\ \isaconst{gzf{\isacharunderscore}{\kern0pt}ent}\ \isavar{gp}\ \isavar{G}\ \isavar{d}}%
}%
\SNIP{Hybrids-Paper-Statements:thm:gzq-gs-sep-S-0}{%
\isakeywordONE{thm}\isamarkupfalse%
\ gzq{\isacharunderscore}{\kern0pt}gs{\isacharunderscore}{\kern0pt}sep{\isacharunderscore}{\kern0pt}S%
\isanewline%
}%
\SNIP{Hybrids-Paper-Statements:thm:gzq-gs-sep-S-1}{%
\isa{\isaconst{osnd}\ {\isacharparenleft}{\kern0pt}\isaconst{dest{\isadigit{2}}}\ {\isasymlbrace}\isaconst{roApp}{\isasymrbrace}\ {\isacharparenleft}{\kern0pt}\isaconst{ofst}\ {\isacharparenleft}{\kern0pt}\isaconst{dest{\isadigit{2}}}\ {\isasymlbrace}\isaconst{roApp}{\isasymrbrace}\ {\isacharparenleft}{\kern0pt}\isaconst{osnd}\ {\isacharparenleft}{\kern0pt}\isaconst{dest{\isadigit{2}}}\ {\isasymlbrace}\isaconst{roApp}{\isasymrbrace}\ {\isacharparenleft}{\kern0pt}\isaconst{gzS}\ {\isacharparenleft}{\kern0pt}\isaconst{gzSep}\ \isavar{a}\ \isavar{f}{\isacharparenright}{\kern0pt}{\isacharparenright}{\kern0pt}{\isacharparenright}{\kern0pt}{\isacharparenright}{\kern0pt}{\isacharparenright}{\kern0pt}{\isacharparenright}{\kern0pt}{\isacharparenright}{\kern0pt}\ {\isacharequal}{\kern0pt}\ \isavar{a}\isasep\isanewline%
}%
\SNIP{Hybrids-Paper-Statements:thm:gzq-gs-sep-S-2}{%
\isaconst{osnd}\ {\isacharparenleft}{\kern0pt}\isaconst{dest{\isadigit{2}}}\ {\isasymlbrace}\isaconst{roApp}{\isasymrbrace}\ {\isacharparenleft}{\kern0pt}\isaconst{osnd}\ {\isacharparenleft}{\kern0pt}\isaconst{dest{\isadigit{2}}}\ {\isasymlbrace}\isaconst{roApp}{\isasymrbrace}\ {\isacharparenleft}{\kern0pt}\isaconst{gzS}\ {\isacharparenleft}{\kern0pt}\isaconst{gzSep}\ \isavar{a}\ \isavar{f}{\isacharparenright}{\kern0pt}{\isacharparenright}{\kern0pt}{\isacharparenright}{\kern0pt}{\isacharparenright}{\kern0pt}{\isacharparenright}{\kern0pt}\ {\isacharequal}{\kern0pt}\ \isavar{f}}%
}%
\SNIP{Hybrids-Paper-Statements:thm:hc-mem-unf-0}{%
\isakeywordONE{thm}\isamarkupfalse%
\ hc{\isacharunderscore}{\kern0pt}mem{\isacharunderscore}{\kern0pt}unf%
\isanewline%
}%
\SNIP{Hybrids-Paper-Statements:thm:hc-mem-unf-1}{%
\isa{\isaconst{hcMem}\ \isavar{y}\ \isavar{x}\ {\isacharequal}{\kern0pt}\ \isactrlbold {\isasymnot}\isactrlbold A\ \isactrlbold {\isasymcdot}\ {\isacharparenleft}{\kern0pt}\isactrlbold {\isasymlambda}{\isacharparenleft}{\kern0pt}\isactrlbold {\isasymnot}\isaconst{hcD}\ {\isacharparenleft}{\kern0pt}{\isasymupharpoonleft}\isavar{x}{\isacharparenright}{\kern0pt}\ \isactrlbold v\isactrlsub {\isadigit{0}}\ \isactrlbold {\isacharequal}{\kern0pt}\ \isactrlbold S\ {\isacharparenleft}{\kern0pt}\isactrlbold S\ {\isacharparenleft}{\kern0pt}{\isasymupharpoonleft}\isavar{y}{\isacharparenright}{\kern0pt}{\isacharparenright}{\kern0pt}{\isacharparenright}{\kern0pt}{\isacharparenright}{\kern0pt}}%
}%
\SNIP{Hybrids-Paper-Statements:thm:iChkI-genuine-proves-0}{%
\isakeywordONE{thm}\isamarkupfalse%
\ iChkI{\isacharunderscore}{\kern0pt}genuine{\isacharunderscore}{\kern0pt}proves%
\isanewline%
}%
\SNIP{Hybrids-Paper-Statements:thm:iChkI-genuine-proves-1}{%
\isa{{\isasymemptyset}\ {\isasymturnstile}\ \isaconst{iChkD}\ {\isacharparenleft}{\kern0pt}\isaconst{drvChkIdxG}\ {\isacharparenleft}{\kern0pt}\isaconst{drvChkList}\ {\isacharat}{\kern0pt}\ {\isacharbrackleft}{\kern0pt}\isaconst{chkGfixIdx}{\isacharbrackright}{\kern0pt}{\isacharparenright}{\kern0pt}{\isacharparenright}{\kern0pt}\ {\isacharparenleft}{\kern0pt}\isactrlbold n\isavar{p}{\isacharparenright}{\kern0pt}\ {\isacharparenleft}{\kern0pt}\isactrlbold n{\isasymlbrace}\isavar{c}{\isasymrbrace}{\isacharparenright}{\kern0pt}\ {\isasymLongrightarrow}\ {\isasymexists}\isabound{P}{\isachardot}{\kern0pt}\ \isavar{p}\ {\isacharequal}{\kern0pt}\ {\isasymlbrace}\isabound{P}{\isasymrbrace}\ {\isasymand}\ \isaconst{prf{\isacharunderscore}{\kern0pt}derives{\isachardot}{\kern0pt}proves}\ \isaconst{gi{\isachardot}{\kern0pt}derives}\ \isabound{P}\ {\isasymemptyset}\ \isavar{c}}%
}%
\SNIP{Hybrids-Paper-Statements:thm:iChk-genuine-proves-0}{%
\isakeywordONE{thm}\isamarkupfalse%
\ iChk{\isacharunderscore}{\kern0pt}genuine{\isacharunderscore}{\kern0pt}proves%
\isanewline%
}%
\SNIP{Hybrids-Paper-Statements:thm:iChk-genuine-proves-1}{%
\isa{{\isasymemptyset}\ {\isasymturnstile}\ \isaconst{iChk}\ {\isacharparenleft}{\kern0pt}\isactrlbold n\isavar{p}{\isacharparenright}{\kern0pt}\ {\isacharparenleft}{\kern0pt}\isactrlbold n{\isasymlbrace}\isavar{c}{\isasymrbrace}{\isacharparenright}{\kern0pt}\ {\isasymLongrightarrow}\ {\isasymexists}\isabound{P}{\isachardot}{\kern0pt}\ \isavar{p}\ {\isacharequal}{\kern0pt}\ {\isasymlbrace}\isabound{P}{\isasymrbrace}\ {\isasymand}\ \isabound{P}\ {\isasymP}{\isasymlbrakk}{\isasymemptyset}\ {\isasymturnstile}\ \isavar{c}{\isasymrbrakk}}%
}%
\SNIP{Hybrids-Paper-Statements:thm:ir-cmp-num2-0}{%
\isakeywordONE{thm}\isamarkupfalse%
\ ir{\isacharunderscore}{\kern0pt}cmp{\isacharunderscore}{\kern0pt}num{\isadigit{2}}%
\isanewline%
}%
\SNIP{Hybrids-Paper-Statements:thm:ir-cmp-num2-1}{%
\isa{{\isasymlbrakk}\isavar{{\isasymGamma}}\ {\isasymturnstile}\ \isavar{a}\ \isactrlbold {\isacharequal}{\kern0pt}\ \isactrlbold n\isavar{x}{\isacharsemicolon}{\kern0pt}\ \isavar{{\isasymGamma}}\ {\isasymturnstile}\ \isavar{b}\ \isactrlbold {\isacharequal}{\kern0pt}\ \isactrlbold n\isavar{y}{\isasymrbrakk}\ {\isasymLongrightarrow}\ \isavar{{\isasymGamma}}\ {\isasymturnstile}\ \isaconst{cmp}\ \isavar{K}\ \isactrlbold {\isasymcdot}\ \isavar{a}\ \isactrlbold {\isasymcdot}\ \isavar{b}\ \isactrlbold {\isacharequal}{\kern0pt}\ \isactrlbold n\isaconst{pr{\isadigit{2}}fi}\ \isavar{K}\ \isavar{x}\ \isavar{y}}%
}%
\SNIP{Hybrids-Paper-Statements:thm:ir-disj-prop-0}{%
\isakeywordONE{thm}\isamarkupfalse%
\ ir{\isacharunderscore}{\kern0pt}disj{\isacharunderscore}{\kern0pt}prop%
\isanewline%
}%
\SNIP{Hybrids-Paper-Statements:thm:ir-disj-prop-1}{%
\isa{{\isasymemptyset}\ {\isasymturnstile}\ \isavar{a}\ \isactrlbold {\isasymor}\ \isavar{b}\ {\isasymLongrightarrow}\ {\isasymemptyset}\ {\isasymturnstile}\ \isavar{a}\ {\isasymor}\ {\isasymemptyset}\ {\isasymturnstile}\ \isavar{b}}%
}%
\SNIP{Hybrids-Paper-Statements:thm:ir-mkAppS-code-0}{%
\isakeywordONE{thm}\isamarkupfalse%
\ ir{\isacharunderscore}{\kern0pt}mkAppS{\isacharunderscore}{\kern0pt}code%
\isanewline%
}%
\SNIP{Hybrids-Paper-Statements:thm:ir-mkAppS-code-1}{%
\isa{{\isasymlbrakk}\isavar{{\isasymGamma}}\ {\isasymturnstile}\ \isavar{a}\ \isactrlbold {\isacharequal}{\kern0pt}\ \isactrlbold n{\isasymlbrace}\isavar{f}{\isasymrbrace}{\isacharsemicolon}{\kern0pt}\ \isavar{{\isasymGamma}}\ {\isasymturnstile}\ \isavar{b}\ \isactrlbold {\isacharequal}{\kern0pt}\ \isactrlbold n{\isasymlbrace}\isavar{u}{\isasymrbrace}{\isasymrbrakk}\ {\isasymLongrightarrow}\ \isavar{{\isasymGamma}}\ {\isasymturnstile}\ \isaconst{mkAppS}\ \isavar{a}\ \isavar{b}\ \isactrlbold {\isacharequal}{\kern0pt}\ \isactrlbold n{\isasymlbrace}\isavar{f}\ \isactrlbold {\isasymcdot}\ \isavar{u}{\isasymrbrace}}%
}%
\SNIP{Hybrids-Paper-Statements:thm:ir-num-ne-0}{%
\isakeywordONE{thm}\isamarkupfalse%
\ ir{\isacharunderscore}{\kern0pt}num{\isacharunderscore}{\kern0pt}ne%
\isanewline%
}%
\SNIP{Hybrids-Paper-Statements:thm:ir-num-ne-1}{%
\isa{\isavar{j}\ {\isasymnoteq}\ \isavar{k}\ {\isasymLongrightarrow}\ \isavar{{\isasymGamma}}\ {\isasymturnstile}\ \isactrlbold n\isavar{j}\ \isactrlbold {\isasymnoteq}\ \isactrlbold n\isavar{k}}%
}%
\SNIP{Hybrids-Paper-Statements:thm:ir-zero-or-sucR-0}{%
\isakeywordONE{thm}\isamarkupfalse%
\ ir{\isacharunderscore}{\kern0pt}zero{\isacharunderscore}{\kern0pt}or{\isacharunderscore}{\kern0pt}sucR%
\isanewline%
}%
\SNIP{Hybrids-Paper-Statements:thm:ir-zero-or-sucR-1}{%
\isa{\isavar{{\isasymGamma}}\ {\isasymturnstile}\ \isavar{x}\ \isactrlbold N\ {\isasymLongrightarrow}\ \isavar{{\isasymGamma}}\ {\isasymturnstile}\ \isavar{x}\ \isactrlbold {\isacharequal}{\kern0pt}\ \isactrlbold {\isadigit{0}}\ \isactrlbold {\isasymor}\ \isavar{x}\ \isactrlbold {\isacharequal}{\kern0pt}\ \isactrlbold S\ \isaconst{trmPredR}\ \isavar{x}}%
}%
\SNIP{Hybrids-Paper-Statements:thm:n2pr-dec-fset-cpx-0}{%
\isakeywordONE{thm}\isamarkupfalse%
\ n{\isadigit{2}}pr{\isacharunderscore}{\kern0pt}dec{\isacharunderscore}{\kern0pt}fset{\isacharunderscore}{\kern0pt}cpx%
\isanewline%
}%
\SNIP{Hybrids-Paper-Statements:thm:n2pr-dec-fset-cpx-1}{%
\isa{\isaconst{n{\isadigit{2}}pr}\ {\isacharparenleft}{\kern0pt}{\isasymlambda}\isabound{x}\ \isabound{y}{\isachardot}{\kern0pt}\ {\isasymlbrace}\isaconst{decode}\ {\isacharparenleft}{\kern0pt}\isaconst{cpx}\ \isabound{x}{\isacharparenright}{\kern0pt}{\isasymrbrace}{\isacharparenright}{\kern0pt}}%
}%
\SNIP{Hybrids-Paper-Statements:thm:n2pr-gzBallI-0}{%
\isakeywordONE{thm}\isamarkupfalse%
\ n{\isadigit{2}}pr{\isacharunderscore}{\kern0pt}gzBallI%
\isanewline%
}%
\SNIP{Hybrids-Paper-Statements:thm:n2pr-gzBallI-1}{%
\isa{{\isasymlbrakk}\isaconst{n{\isadigit{2}}pr}\ {\isacharparenleft}{\kern0pt}{\isasymlambda}\isabound{x}\ \isabound{y}{\isachardot}{\kern0pt}\ {\isasymlbrace}\isavar{a}\ \isabound{x}\ \isabound{y}{\isasymrbrace}{\isacharparenright}{\kern0pt}{\isacharsemicolon}{\kern0pt}\ \isaconst{n{\isadigit{2}}pr}\ {\isacharparenleft}{\kern0pt}{\isasymlambda}\isabound{x}\ \isabound{y}{\isachardot}{\kern0pt}\ {\isasymlbrace}\isavar{g}\ \isabound{x}\ \isabound{y}{\isasymrbrace}{\isacharparenright}{\kern0pt}{\isasymrbrakk}\ {\isasymLongrightarrow}\ \isaconst{n{\isadigit{2}}pr}\ {\isacharparenleft}{\kern0pt}{\isasymlambda}\isabound{x}\ \isabound{y}{\isachardot}{\kern0pt}\ {\isasymlbrace}\isaconst{gset{\isacharunderscore}{\kern0pt}ops{\isachardot}{\kern0pt}sBall}\ \isaconst{gzMem}\ \isaconst{gzAll}\ {\isacharparenleft}{\kern0pt}\isavar{a}\ \isabound{x}\ \isabound{y}{\isacharparenright}{\kern0pt}\ {\isacharparenleft}{\kern0pt}\isavar{g}\ \isabound{x}\ \isabound{y}{\isacharparenright}{\kern0pt}{\isasymrbrace}{\isacharparenright}{\kern0pt}}%
}%
\SNIP{Hybrids-Paper-Statements:thm:n2pr-gzSepI-0}{%
\isakeywordONE{thm}\isamarkupfalse%
\ n{\isadigit{2}}pr{\isacharunderscore}{\kern0pt}gzSepI%
\isanewline%
}%
\SNIP{Hybrids-Paper-Statements:thm:n2pr-gzSepI-1}{%
\isa{{\isasymlbrakk}\isaconst{n{\isadigit{2}}pr}\ {\isacharparenleft}{\kern0pt}{\isasymlambda}\isabound{x}\ \isabound{y}{\isachardot}{\kern0pt}\ {\isasymlbrace}\isavar{a}\ \isabound{x}\ \isabound{y}{\isasymrbrace}{\isacharparenright}{\kern0pt}{\isacharsemicolon}{\kern0pt}\ \isaconst{n{\isadigit{2}}pr}\ {\isacharparenleft}{\kern0pt}{\isasymlambda}\isabound{x}\ \isabound{y}{\isachardot}{\kern0pt}\ {\isasymlbrace}\isavar{b}\ \isabound{x}\ \isabound{y}{\isasymrbrace}{\isacharparenright}{\kern0pt}{\isasymrbrakk}\ {\isasymLongrightarrow}\ \isaconst{n{\isadigit{2}}pr}\ {\isacharparenleft}{\kern0pt}{\isasymlambda}\isabound{x}\ \isabound{y}{\isachardot}{\kern0pt}\ {\isasymlbrace}\isaconst{gzSep}\ {\isacharparenleft}{\kern0pt}\isavar{a}\ \isabound{x}\ \isabound{y}{\isacharparenright}{\kern0pt}\ {\isacharparenleft}{\kern0pt}\isavar{b}\ \isabound{x}\ \isabound{y}{\isacharparenright}{\kern0pt}{\isasymrbrace}{\isacharparenright}{\kern0pt}}%
}%
\SNIP{Hybrids-Paper-Statements:thm:n2pr-gzf-derives-0}{%
\isakeywordONE{thm}\isamarkupfalse%
\ n{\isadigit{2}}pr{\isacharunderscore}{\kern0pt}gzf{\isacharunderscore}{\kern0pt}derives%
\isanewline%
}%
\SNIP{Hybrids-Paper-Statements:thm:n2pr-gzf-derives-1}{%
\isa{\isaconst{n{\isadigit{2}}pr}\ {\isacharparenleft}{\kern0pt}{\isasymlambda}\isabound{x}\ \isabound{y}{\isachardot}{\kern0pt}\ {\isasymlbrace}\isaconst{try{\isacharunderscore}{\kern0pt}rule}\ {\isacharparenleft}{\kern0pt}\isaconst{gzf{\isacharunderscore}{\kern0pt}derives}\ \isavar{gp}{\isacharparenright}{\kern0pt}\ \isabound{x}\ \isabound{y}{\isasymrbrace}{\isacharparenright}{\kern0pt}}%
}%
\SNIP{Hybrids-Paper-Statements:thm:n2pr-hstepx-finite-0}{%
\isakeywordONE{thm}\isamarkupfalse%
\ n{\isadigit{2}}pr{\isacharunderscore}{\kern0pt}hstepx{\isacharunderscore}{\kern0pt}finite%
\isanewline%
}%
\SNIP{Hybrids-Paper-Statements:thm:n2pr-hstepx-finite-1}{%
\isa{{\isasymlbrakk}\isaconst{finite}\ \isavar{E}{\isacharsemicolon}{\kern0pt}\ \isaconst{n{\isadigit{2}}pr}\ {\isacharparenleft}{\kern0pt}{\isasymlambda}\isabound{x}\ \isabound{y}{\isachardot}{\kern0pt}\ {\isasymlbrace}\isavar{c}\ \isabound{x}\ \isabound{y}{\isasymrbrace}{\isacharparenright}{\kern0pt}{\isacharsemicolon}{\kern0pt}\ \isaconst{n{\isadigit{2}}pr}\ {\isacharparenleft}{\kern0pt}{\isasymlambda}\isabound{x}\ \isabound{y}{\isachardot}{\kern0pt}\ {\isasymlbrace}\isavar{c{\isacharprime}{\kern0pt}}\ \isabound{x}\ \isabound{y}{\isasymrbrace}{\isacharparenright}{\kern0pt}{\isasymrbrakk}\ {\isasymLongrightarrow}\ \isaconst{n{\isadigit{2}}pr}\ {\isacharparenleft}{\kern0pt}{\isasymlambda}\isabound{x}\ \isabound{y}{\isachardot}{\kern0pt}\ {\isasymlbrace}\isaconst{hstepx}\ \isavar{E}\ {\isacharparenleft}{\kern0pt}\isavar{c}\ \isabound{x}\ \isabound{y}{\isacharparenright}{\kern0pt}\ {\isacharparenleft}{\kern0pt}\isavar{c{\isacharprime}{\kern0pt}}\ \isabound{x}\ \isabound{y}{\isacharparenright}{\kern0pt}{\isasymrbrace}{\isacharparenright}{\kern0pt}}%
}%
\SNIP{Hybrids-Paper-Statements:thm:n2pr-mem-finite-0}{%
\isakeywordONE{thm}\isamarkupfalse%
\ n{\isadigit{2}}pr{\isacharunderscore}{\kern0pt}mem{\isacharunderscore}{\kern0pt}finite%
\isanewline%
}%
\SNIP{Hybrids-Paper-Statements:thm:n2pr-mem-finite-1}{%
\isa{{\isasymlbrakk}\isaconst{finite}\ \isavar{E}{\isacharsemicolon}{\kern0pt}\ \isaconst{n{\isadigit{2}}pr}\ \isavar{p}{\isasymrbrakk}\ {\isasymLongrightarrow}\ \isaconst{n{\isadigit{2}}pr}\ {\isacharparenleft}{\kern0pt}{\isasymlambda}\isabound{x}\ \isabound{y}{\isachardot}{\kern0pt}\ {\isasymlbrace}\isavar{p}\ \isabound{x}\ \isabound{y}\ {\isasymin}\ \isavar{E}{\isasymrbrace}{\isacharparenright}{\kern0pt}}%
}%
\SNIP{Hybrids-Paper-Statements:thm:n2pr-wftxI-0}{%
\isakeywordONE{thm}\isamarkupfalse%
\ n{\isadigit{2}}pr{\isacharunderscore}{\kern0pt}wftxI%
\isanewline%
}%
\SNIP{Hybrids-Paper-Statements:thm:n2pr-wftxI-1}{%
\isa{{\isasymlbrakk}{\isasymAnd}\isabound{p}{\isachardot}{\kern0pt}\ \isaconst{n{\isadigit{2}}pr}\ \isabound{p}\ {\isasymLongrightarrow}\ \isaconst{n{\isadigit{2}}pr}\ {\isacharparenleft}{\kern0pt}{\isasymlambda}\isabound{x}\ \isabound{y}{\isachardot}{\kern0pt}\ {\isasymlbrace}\isabound{p}\ \isabound{x}\ \isabound{y}\ {\isasymin}\ \isavar{E}{\isasymrbrace}{\isacharparenright}{\kern0pt}{\isacharsemicolon}{\kern0pt}\ \isaconst{n{\isadigit{2}}pr}\ {\isacharparenleft}{\kern0pt}{\isasymlambda}\isabound{x}\ \isabound{y}{\isachardot}{\kern0pt}\ {\isasymlbrace}\isavar{t}\ \isabound{x}\ \isabound{y}{\isasymrbrace}{\isacharparenright}{\kern0pt}{\isasymrbrakk}\ {\isasymLongrightarrow}\ \isaconst{n{\isadigit{2}}pr}\ {\isacharparenleft}{\kern0pt}{\isasymlambda}\isabound{x}\ \isabound{y}{\isachardot}{\kern0pt}\ {\isasymlbrace}\isaconst{wftx}\ \isavar{E}\ {\isacharparenleft}{\kern0pt}\isavar{t}\ \isabound{x}\ \isabound{y}{\isacharparenright}{\kern0pt}{\isasymrbrace}{\isacharparenright}{\kern0pt}}%
}%
\SNIP{Hybrids-Paper-Statements:thm:ndFire-andIdxD-0}{%
\isakeywordONE{thm}\isamarkupfalse%
\ ndFire{\isacharunderscore}{\kern0pt}andIdxD%
\isanewline%
}%
\SNIP{Hybrids-Paper-Statements:thm:ndFire-andIdxD-1}{%
\isa{{\isasymlbrakk}\isavar{{\isasymGamma}}\ {\isasymturnstile}\ \isavar{k}\ \isactrlbold N{\isacharsemicolon}{\kern0pt}\ \isavar{{\isasymGamma}}\ {\isasymturnstile}\ \isaconst{cmp}\ {\isacharparenleft}{\kern0pt}\isaconst{andIdx}\ \isavar{E}\ \isavar{G}{\isacharparenright}{\kern0pt}\ \isactrlbold {\isasymcdot}\ \isaconst{cpPair}\ {\isacharparenleft}{\kern0pt}\isaconst{cpSnd}\ \isavar{k}{\isacharparenright}{\kern0pt}\ {\isacharparenleft}{\kern0pt}\isaconst{cpFst}\ {\isacharparenleft}{\kern0pt}\isaconst{cpFst}\ \isavar{k}{\isacharparenright}{\kern0pt}{\isacharparenright}{\kern0pt}\ \isactrlbold {\isasymcdot}\ \isaconst{cpSnd}\ {\isacharparenleft}{\kern0pt}\isaconst{cpFst}\ \isavar{k}{\isacharparenright}{\kern0pt}\ \isactrlbold {\isasymnoteq}\ \isactrlbold {\isadigit{0}}{\isasymrbrakk}\ {\isasymLongrightarrow}\ \isavar{{\isasymGamma}}\ {\isasymturnstile}\ \isaconst{cmp}\ \isavar{E}\ \isactrlbold {\isasymcdot}\ \isaconst{cpPair}\ {\isacharparenleft}{\kern0pt}\isaconst{cpSnd}\ \isavar{k}{\isacharparenright}{\kern0pt}\ {\isacharparenleft}{\kern0pt}\isaconst{cpFst}\ {\isacharparenleft}{\kern0pt}\isaconst{cpFst}\ \isavar{k}{\isacharparenright}{\kern0pt}{\isacharparenright}{\kern0pt}\ \isactrlbold {\isasymcdot}\ \isaconst{cpSnd}\ {\isacharparenleft}{\kern0pt}\isaconst{cpFst}\ \isavar{k}{\isacharparenright}{\kern0pt}\ \isactrlbold {\isasymnoteq}\ \isactrlbold {\isadigit{0}}}%
}%
\SNIP{Hybrids-Paper-Statements:thm:ndFire-cite1c-andD-0}{%
\isakeywordONE{thm}\isamarkupfalse%
\ ndFire{\isacharunderscore}{\kern0pt}cite{\isadigit{1}}c{\isacharunderscore}{\kern0pt}andD%
\isanewline%
}%
\SNIP{Hybrids-Paper-Statements:thm:ndFire-cite1c-andD-1}{%
\isa{{\isasymlbrakk}\isavar{{\isasymGamma}}\ {\isasymturnstile}\ \isavar{k}\ \isactrlbold N{\isacharsemicolon}{\kern0pt}\ \isavar{{\isasymGamma}}\ {\isasymturnstile}\ \isaconst{cmp}\ {\isacharparenleft}{\kern0pt}\isaconst{cite{\isadigit{1}}cIdx}\ {\isacharparenleft}{\kern0pt}\isaconst{andIdx}\ \isavar{P}\ \isavar{G}{\isacharparenright}{\kern0pt}{\isacharparenright}{\kern0pt}\ \isactrlbold {\isasymcdot}\ \isaconst{cpPair}\ {\isacharparenleft}{\kern0pt}\isaconst{cpSnd}\ \isavar{k}{\isacharparenright}{\kern0pt}\ {\isacharparenleft}{\kern0pt}\isaconst{cpFst}\ {\isacharparenleft}{\kern0pt}\isaconst{cpFst}\ \isavar{k}{\isacharparenright}{\kern0pt}{\isacharparenright}{\kern0pt}\ \isactrlbold {\isasymcdot}\ \isaconst{cpSnd}\ {\isacharparenleft}{\kern0pt}\isaconst{cpFst}\ \isavar{k}{\isacharparenright}{\kern0pt}\ \isactrlbold {\isasymnoteq}\ \isactrlbold {\isadigit{0}}{\isasymrbrakk}\ {\isasymLongrightarrow}\ \isavar{{\isasymGamma}}\ {\isasymturnstile}\ \isaconst{cmp}\ {\isacharparenleft}{\kern0pt}\isaconst{cite{\isadigit{1}}cIdx}\ \isavar{P}{\isacharparenright}{\kern0pt}\ \isactrlbold {\isasymcdot}\ \isaconst{cpPair}\ {\isacharparenleft}{\kern0pt}\isaconst{cpSnd}\ \isavar{k}{\isacharparenright}{\kern0pt}\ {\isacharparenleft}{\kern0pt}\isaconst{cpFst}\ {\isacharparenleft}{\kern0pt}\isaconst{cpFst}\ \isavar{k}{\isacharparenright}{\kern0pt}{\isacharparenright}{\kern0pt}\ \isactrlbold {\isasymcdot}\ \isaconst{cpSnd}\ {\isacharparenleft}{\kern0pt}\isaconst{cpFst}\ \isavar{k}{\isacharparenright}{\kern0pt}\ \isactrlbold {\isasymnoteq}\ \isactrlbold {\isadigit{0}}}%
}%
\SNIP{Hybrids-Paper-Statements:thm:ofam-ati-premise-0}{%
\isakeywordONE{thm}\isamarkupfalse%
\ ofam{\isacharunderscore}{\kern0pt}ati{\isacharunderscore}{\kern0pt}premise%
\isanewline%
}%
\SNIP{Hybrids-Paper-Statements:thm:ofam-ati-premise-1}{%
\isa{{\isasymemptyset}\ {\isasymturnstile}\ \isactrlbold A\ \isactrlbold {\isasymcdot}\ {\isacharparenleft}{\kern0pt}\isactrlbold {\isasymlambda}{\isacharparenleft}{\kern0pt}{\isacharparenleft}{\kern0pt}{\isasymupharpoonleft}\isaconst{ofam}\ \isavar{x}{\isacharparenright}{\kern0pt}\ \isactrlbold {\isasymcdot}\ \isactrlbold v\isactrlsub {\isadigit{0}}\ \isactrlbold B{\isacharparenright}{\kern0pt}{\isacharparenright}{\kern0pt}}%
}%
\SNIP{Hybrids-Paper-Statements:thm:ofam-inst-refute-0}{%
\isakeywordONE{thm}\isamarkupfalse%
\ ofam{\isacharunderscore}{\kern0pt}inst{\isacharunderscore}{\kern0pt}refute%
\isanewline%
}%
\SNIP{Hybrids-Paper-Statements:thm:ofam-inst-refute-1}{%
\isa{\isaconst{sfApp}\ {\isasymlangle}\isavar{x}{\isacharcomma}{\kern0pt}\isavar{x}{\isasymrangle}\ \isavar{n}\ {\isasymnoteq}\ {\isadigit{0}}\ {\isasymLongrightarrow}\ {\isasymemptyset}\ {\isasymturnstile}\ \isactrlbold {\isasymnot}\isaconst{ofam}\ \isavar{x}\ \isactrlbold {\isasymcdot}\ {\isacharparenleft}{\kern0pt}\isactrlbold n\isavar{n}{\isacharparenright}{\kern0pt}}%
}%
\SNIP{Hybrids-Paper-Statements:thm:om-hstep-rev-omv-0}{%
\isakeywordONE{thm}\isamarkupfalse%
\ om{\isacharunderscore}{\kern0pt}hstep{\isacharunderscore}{\kern0pt}rev{\isacharunderscore}{\kern0pt}omv%
\isanewline%
}%
\SNIP{Hybrids-Paper-Statements:thm:om-hstep-rev-omv-1}{%
\isa{{\isasymlbrakk}\isaconst{hstep}\ \isavar{c}\ \isavar{c{\isacharprime}{\kern0pt}}{\isacharsemicolon}{\kern0pt}\ \isaconst{omv}\ \isavar{c}\ \isavar{r}{\isasymrbrakk}\ {\isasymLongrightarrow}\ \isaconst{omv}\ \isavar{c{\isacharprime}{\kern0pt}}\ \isavar{r}}%
}%
\SNIP{Hybrids-Paper-Statements:thm:om-osr-reflect-0}{%
\isakeywordONE{thm}\isamarkupfalse%
\ om{\isacharunderscore}{\kern0pt}osr{\isacharunderscore}{\kern0pt}reflect%
\isanewline%
}%
\SNIP{Hybrids-Paper-Statements:thm:om-osr-reflect-1}{%
\isa{{\isasymlbrakk}\isaconst{omh}\ \isavar{t}\ \isavar{w}{\isacharsemicolon}{\kern0pt}\ \isaconst{afree}\ \isavar{t}{\isasymrbrakk}\ {\isasymLongrightarrow}\ {\isacharparenleft}{\kern0pt}{\isasymexists}\isabound{s}{\isachardot}{\kern0pt}\ \isaconst{hev}\ \isabound{s}\ \isavar{t}\ \isavar{w}{\isacharparenright}{\kern0pt}\ {\isasymand}\ \isaconst{rhafree}\ \isavar{w}\isasep\isanewline%
}%
\SNIP{Hybrids-Paper-Statements:thm:om-osr-reflect-2}{%
{\isasymlbrakk}\isaconst{omv}\ \isavar{t}\ \isavar{r}{\isacharsemicolon}{\kern0pt}\ \isaconst{afree}\ \isavar{t}{\isasymrbrakk}\ {\isasymLongrightarrow}\ {\isasymexists}\isabound{s}{\isachardot}{\kern0pt}\ \isaconst{osr}\ \isabound{s}\ \isavar{t}\ \isavar{r}}%
}%
\SNIP{Hybrids-Paper-Statements:thm:omv-Aapp-inv-0}{%
\isakeywordONE{thm}\isamarkupfalse%
\ omv{\isacharunderscore}{\kern0pt}Aapp{\isacharunderscore}{\kern0pt}inv%
\isanewline%
}%
\SNIP{Hybrids-Paper-Statements:thm:omv-Aapp-inv-1}{%
\isa{{\isasymlbrakk}\isaconst{omv}\ {\isacharparenleft}{\kern0pt}\isactrlbold A\ \isactrlbold {\isasymcdot}\ \isavar{u}{\isacharparenright}{\kern0pt}\ \isavar{r}{\isacharsemicolon}{\kern0pt}\ {\isasymlbrakk}\isavar{r}\ {\isacharequal}{\kern0pt}\ {\isasymlbrace}\isaconst{True}{\isasymrbrace}{\isacharsemicolon}{\kern0pt}\ {\isasymAnd}\isabound{n}{\isachardot}{\kern0pt}\ \isaconst{omv}\ {\isacharparenleft}{\kern0pt}\isavar{u}\ \isactrlbold {\isasymcdot}\ {\isacharparenleft}{\kern0pt}\isactrlbold n\isabound{n}{\isacharparenright}{\kern0pt}{\isacharparenright}{\kern0pt}\ {\isasymlbrace}\isaconst{True}{\isasymrbrace}{\isasymrbrakk}\ {\isasymLongrightarrow}\ \isavar{thesis}{\isacharsemicolon}{\kern0pt}\ {\isasymAnd}\isabound{i}{\isachardot}{\kern0pt}\ {\isasymlbrakk}\isavar{r}\ {\isacharequal}{\kern0pt}\ {\isasymlbrace}\isaconst{False}{\isasymrbrace}{\isacharsemicolon}{\kern0pt}\ \isaconst{omv}\ {\isacharparenleft}{\kern0pt}\isavar{u}\ \isactrlbold {\isasymcdot}\ {\isacharparenleft}{\kern0pt}\isactrlbold n\isabound{i}{\isacharparenright}{\kern0pt}{\isacharparenright}{\kern0pt}\ {\isasymlbrace}\isaconst{False}{\isasymrbrace}{\isasymrbrakk}\ {\isasymLongrightarrow}\ \isavar{thesis}{\isasymrbrakk}\ {\isasymLongrightarrow}\ \isavar{thesis}}%
}%
\SNIP{Hybrids-Paper-Statements:thm:omv-all-of-instances-0}{%
\isakeywordONE{thm}\isamarkupfalse%
\ omv{\isacharunderscore}{\kern0pt}all{\isacharunderscore}{\kern0pt}of{\isacharunderscore}{\kern0pt}instances%
\isanewline%
}%
\SNIP{Hybrids-Paper-Statements:thm:omv-all-of-instances-1}{%
\isa{{\isacharparenleft}{\kern0pt}{\isasymAnd}\isabound{n}{\isachardot}{\kern0pt}\ {\isasymemptyset}\ {\isasymturnstile}\ \isaconst{bsub}\ {\isacharparenleft}{\kern0pt}\isactrlbold n\isabound{n}{\isacharparenright}{\kern0pt}\ \isavar{b}{\isacharparenright}{\kern0pt}\ {\isasymLongrightarrow}\ \isaconst{omv}\ {\isacharparenleft}{\kern0pt}\isactrlbold A\ \isactrlbold {\isasymcdot}\ {\isacharparenleft}{\kern0pt}\isactrlbold {\isasymlambda}\isavar{b}{\isacharparenright}{\kern0pt}{\isacharparenright}{\kern0pt}\ {\isasymlbrace}\isaconst{True}{\isasymrbrace}}%
}%
\SNIP{Hybrids-Paper-Statements:thm:omv-eq-inv-0}{%
\isakeywordONE{thm}\isamarkupfalse%
\ omv{\isacharunderscore}{\kern0pt}eq{\isacharunderscore}{\kern0pt}inv%
\isanewline%
}%
\SNIP{Hybrids-Paper-Statements:thm:omv-eq-inv-1}{%
\isa{\isaconst{omv}\ {\isacharparenleft}{\kern0pt}\isavar{a}\ \isactrlbold {\isacharequal}{\kern0pt}\ \isavar{b}{\isacharparenright}{\kern0pt}\ \isavar{r}\ {\isasymLongrightarrow}\ {\isasymexists}\isabound{na}\ \isabound{nb}{\isachardot}{\kern0pt}\ \isaconst{omv}\ \isavar{a}\ \isabound{na}\ {\isasymand}\ \isaconst{omv}\ \isavar{b}\ \isabound{nb}\ {\isasymand}\ \isavar{r}\ {\isacharequal}{\kern0pt}\ {\isasymlbrace}\isabound{na}\ {\isacharequal}{\kern0pt}\ \isabound{nb}{\isasymrbrace}}%
}%
\SNIP{Hybrids-Paper-Statements:thm:omv-not-all-witness-0}{%
\isakeywordONE{thm}\isamarkupfalse%
\ omv{\isacharunderscore}{\kern0pt}not{\isacharunderscore}{\kern0pt}all{\isacharunderscore}{\kern0pt}witness%
\isanewline%
}%
\SNIP{Hybrids-Paper-Statements:thm:omv-not-all-witness-1}{%
\isa{\isaconst{omv}\ {\isacharparenleft}{\kern0pt}\isactrlbold {\isasymnot}\isactrlbold A\ \isactrlbold {\isasymcdot}\ \isavar{u}{\isacharparenright}{\kern0pt}\ {\isasymlbrace}\isaconst{True}{\isasymrbrace}\ {\isasymLongrightarrow}\ {\isasymexists}\isabound{n}{\isachardot}{\kern0pt}\ \isaconst{omv}\ {\isacharparenleft}{\kern0pt}\isavar{u}\ \isactrlbold {\isasymcdot}\ {\isacharparenleft}{\kern0pt}\isactrlbold n\isabound{n}{\isacharparenright}{\kern0pt}{\isacharparenright}{\kern0pt}\ {\isasymlbrace}\isaconst{False}{\isasymrbrace}}%
}%
\SNIP{Hybrids-Paper-Statements:thm:omv-num-inv-0}{%
\isakeywordONE{thm}\isamarkupfalse%
\ omv{\isacharunderscore}{\kern0pt}num{\isacharunderscore}{\kern0pt}inv%
\isanewline%
}%
\SNIP{Hybrids-Paper-Statements:thm:omv-num-inv-1}{%
\isa{\isaconst{omv}\ {\isacharparenleft}{\kern0pt}\isactrlbold n\isavar{k}{\isacharparenright}{\kern0pt}\ \isavar{r}\ {\isasymLongrightarrow}\ \isavar{r}\ {\isacharequal}{\kern0pt}\ \isavar{k}}%
}%
\SNIP{Hybrids-Paper-Statements:thm:omv-unique-0}{%
\isakeywordONE{thm}\isamarkupfalse%
\ omv{\isacharunderscore}{\kern0pt}unique%
\isanewline%
}%
\SNIP{Hybrids-Paper-Statements:thm:omv-unique-1}{%
\isa{{\isasymlbrakk}\isaconst{omv}\ \isavar{t}\ \isavar{r}{\isacharsemicolon}{\kern0pt}\ \isaconst{omv}\ \isavar{t}\ \isavar{r{\isacharprime}{\kern0pt}}{\isasymrbrakk}\ {\isasymLongrightarrow}\ \isavar{r{\isacharprime}{\kern0pt}}\ {\isacharequal}{\kern0pt}\ \isavar{r}}%
}%
\SNIP{Hybrids-Paper-Statements:thm:osr-A-app-False-inv-0}{%
\isakeywordONE{thm}\isamarkupfalse%
\ osr{\isacharunderscore}{\kern0pt}A{\isacharunderscore}{\kern0pt}app{\isacharunderscore}{\kern0pt}False{\isacharunderscore}{\kern0pt}inv%
\isanewline%
}%
\SNIP{Hybrids-Paper-Statements:thm:osr-A-app-False-inv-1}{%
\isa{\isaconst{osr}\ \isavar{s}\ {\isacharparenleft}{\kern0pt}\isactrlbold A\ \isactrlbold {\isasymcdot}\ \isavar{u}{\isacharparenright}{\kern0pt}\ {\isasymlbrace}\isaconst{False}{\isasymrbrace}\ {\isasymLongrightarrow}\ {\isasymexists}\isabound{n}{\isachardot}{\kern0pt}\ {\isasymemptyset}\ {\isasymturnstile}\ \isactrlbold {\isasymnot}\isavar{u}\ \isactrlbold {\isasymcdot}\ {\isacharparenleft}{\kern0pt}\isactrlbold n\isabound{n}{\isacharparenright}{\kern0pt}}%
}%
\SNIP{Hybrids-Paper-Statements:thm:pg-rga-gsem-sound-0}{%
\isakeywordONE{thm}\isamarkupfalse%
\ pg{\isacharunderscore}{\kern0pt}rga{\isacharunderscore}{\kern0pt}gsem{\isacharunderscore}{\kern0pt}sound%
\isanewline%
}%
\SNIP{Hybrids-Paper-Statements:thm:pg-rga-gsem-sound-1}{%
\isa{\isaconst{gsem{\isacharunderscore}{\kern0pt}sound}\ \isaconst{derives}\ {\isacharparenleft}{\kern0pt}{\isasymlambda}{\isacharunderscore}{\kern0pt}\ {\isacharunderscore}{\kern0pt}\ {\isacharunderscore}{\kern0pt}{\isachardot}{\kern0pt}\ \isaconst{False}{\isacharparenright}{\kern0pt}}%
}%
\SNIP{Hybrids-Paper-Statements:thm:pgf2-C-N-0}{%
\isakeywordONE{thm}\isamarkupfalse%
\ pgf{\isadigit{2}}{\isacharunderscore}{\kern0pt}C{\isacharunderscore}{\kern0pt}N%
\isanewline%
}%
\SNIP{Hybrids-Paper-Statements:thm:pgf2-C-N-1}{%
\isa{\isavar{{\isasymGamma}}\ {\isasymturnstile}\ \isavar{t}\ \isactrlbold N\ {\isasymLongrightarrow}\ \isavar{{\isasymGamma}}\ {\isasymturnstile}\ \isaconst{pgfC{\isadigit{2}}}\ \isavar{t}\ \isactrlbold N}%
}%
\SNIP{Hybrids-Paper-Statements:thm:pgf2-D-0}{%
\isakeywordONE{thm}\isamarkupfalse%
\ pgf{\isadigit{2}}{\isacharunderscore}{\kern0pt}D%
\isanewline%
}%
\SNIP{Hybrids-Paper-Statements:thm:pgf2-D-1}{%
\isa{{\isasymlbrakk}\isavar{{\isasymGamma}}\ {\isasymturnstile}\ \isavar{t}\ \isactrlbold N{\isacharsemicolon}{\kern0pt}\ \isavar{{\isasymGamma}}\ {\isasymturnstile}\ \isavar{n}\ \isactrlbold N{\isasymrbrakk}\ {\isasymLongrightarrow}\ \isavar{{\isasymGamma}}\ {\isasymturnstile}\ \isaconst{hcD}\ {\isacharparenleft}{\kern0pt}\isaconst{pgfC{\isadigit{2}}}\ \isavar{t}{\isacharparenright}{\kern0pt}\ \isavar{n}\ \isactrlbold {\isacharequal}{\kern0pt}\ \isaconst{cmp}\ \isaconst{pgfG{\isadigit{2}}}\ \isactrlbold {\isasymcdot}\ \isaconst{cpPair}\ \isavar{t}\ \isavar{t}\ \isactrlbold {\isasymcdot}\ \isavar{n}}%
}%
\SNIP{Hybrids-Paper-Statements:thm:pgf2-D-halt-0}{%
\isakeywordONE{thm}\isamarkupfalse%
\ pgf{\isadigit{2}}{\isacharunderscore}{\kern0pt}D{\isacharunderscore}{\kern0pt}halt%
\isanewline%
}%
\SNIP{Hybrids-Paper-Statements:thm:pgf2-D-halt-1}{%
\isa{{\isasymlbrakk}\isavar{{\isasymGamma}}\ {\isasymturnstile}\ \isavar{n}\ \isactrlbold N{\isacharsemicolon}{\kern0pt}\ \isavar{{\isasymGamma}}\ {\isasymturnstile}\ \isaconst{cmp}\ \isaconst{sfiApp}\ \isactrlbold {\isasymcdot}\ {\isacharparenleft}{\kern0pt}\isactrlbold n{\isasymlangle}\isavar{x}{\isacharcomma}{\kern0pt}\isavar{x}{\isasymrangle}{\isacharparenright}{\kern0pt}\ \isactrlbold {\isasymcdot}\ \isavar{n}\ \isactrlbold {\isasymnoteq}\ \isactrlbold {\isadigit{0}}{\isasymrbrakk}\ {\isasymLongrightarrow}\ \isavar{{\isasymGamma}}\ {\isasymturnstile}\ \isaconst{hcD}\ {\isacharparenleft}{\kern0pt}\isaconst{pgfC{\isadigit{2}}}\ {\isacharparenleft}{\kern0pt}\isactrlbold n\isavar{x}{\isacharparenright}{\kern0pt}{\isacharparenright}{\kern0pt}\ \isavar{n}\ \isactrlbold {\isacharequal}{\kern0pt}\ \isactrlbold S\ {\isacharparenleft}{\kern0pt}\isactrlbold S\ \isaconst{hcEmpty}{\isacharparenright}{\kern0pt}}%
}%
\SNIP{Hybrids-Paper-Statements:thm:pgf2-D-num-0}{%
\isakeywordONE{thm}\isamarkupfalse%
\ pgf{\isadigit{2}}{\isacharunderscore}{\kern0pt}D{\isacharunderscore}{\kern0pt}num%
\isanewline%
}%
\SNIP{Hybrids-Paper-Statements:thm:pgf2-D-num-1}{%
\isa{\isavar{{\isasymGamma}}\ {\isasymturnstile}\ \isavar{n}\ \isactrlbold N\ {\isasymLongrightarrow}\ \isavar{{\isasymGamma}}\ {\isasymturnstile}\ \isaconst{hcD}\ {\isacharparenleft}{\kern0pt}\isaconst{pgfC{\isadigit{2}}}\ {\isacharparenleft}{\kern0pt}\isactrlbold n\isavar{x}{\isacharparenright}{\kern0pt}{\isacharparenright}{\kern0pt}\ \isavar{n}\ \isactrlbold {\isacharequal}{\kern0pt}\ \isaconst{cmp}\ \isaconst{pgfG{\isadigit{2}}}\ \isactrlbold {\isasymcdot}\ {\isacharparenleft}{\kern0pt}\isactrlbold n{\isasymlangle}\isavar{x}{\isacharcomma}{\kern0pt}\isavar{x}{\isasymrangle}{\isacharparenright}{\kern0pt}\ \isactrlbold {\isasymcdot}\ \isavar{n}}%
}%
\SNIP{Hybrids-Paper-Statements:thm:pgf2-D-run-0}{%
\isakeywordONE{thm}\isamarkupfalse%
\ pgf{\isadigit{2}}{\isacharunderscore}{\kern0pt}D{\isacharunderscore}{\kern0pt}run%
\isanewline%
}%
\SNIP{Hybrids-Paper-Statements:thm:pgf2-D-run-1}{%
\isa{{\isasymlbrakk}\isavar{{\isasymGamma}}\ {\isasymturnstile}\ \isavar{n}\ \isactrlbold N{\isacharsemicolon}{\kern0pt}\ \isavar{{\isasymGamma}}\ {\isasymturnstile}\ \isaconst{cmp}\ \isaconst{sfiApp}\ \isactrlbold {\isasymcdot}\ {\isacharparenleft}{\kern0pt}\isactrlbold n{\isasymlangle}\isavar{x}{\isacharcomma}{\kern0pt}\isavar{x}{\isasymrangle}{\isacharparenright}{\kern0pt}\ \isactrlbold {\isasymcdot}\ \isavar{n}\ \isactrlbold {\isacharequal}{\kern0pt}\ \isactrlbold {\isadigit{0}}{\isasymrbrakk}\ {\isasymLongrightarrow}\ \isavar{{\isasymGamma}}\ {\isasymturnstile}\ \isaconst{hcD}\ {\isacharparenleft}{\kern0pt}\isaconst{pgfC{\isadigit{2}}}\ {\isacharparenleft}{\kern0pt}\isactrlbold n\isavar{x}{\isacharparenright}{\kern0pt}{\isacharparenright}{\kern0pt}\ \isavar{n}\ \isactrlbold {\isacharequal}{\kern0pt}\ \isactrlbold S\ \isactrlbold {\isadigit{0}}}%
}%
\SNIP{Hybrids-Paper-Statements:thm:pgf2-E-num-0}{%
\isakeywordONE{thm}\isamarkupfalse%
\ pgf{\isadigit{2}}{\isacharunderscore}{\kern0pt}E{\isacharunderscore}{\kern0pt}num%
\isanewline%
}%
\SNIP{Hybrids-Paper-Statements:thm:pgf2-E-num-1}{%
\isa{\isavar{{\isasymGamma}}\ {\isasymturnstile}\ \isaconst{hcEmpty}\ \isactrlbold {\isacharequal}{\kern0pt}\ \isactrlbold n\isaconst{pgfE}}%
}%
\SNIP{Hybrids-Paper-Statements:thm:pgf2-closed-mem-0}{%
\isakeywordONE{thm}\isamarkupfalse%
\ pgf{\isadigit{2}}{\isacharunderscore}{\kern0pt}closed{\isacharunderscore}{\kern0pt}mem%
\isanewline%
}%
\SNIP{Hybrids-Paper-Statements:thm:pgf2-closed-mem-1}{%
\isa{\isaconst{Syntax{\isacharunderscore}{\kern0pt}Term{\isachardot}{\kern0pt}closed}\ {\isacharparenleft}{\kern0pt}\isaconst{hcMem}\ \isaconst{hcEmpty}\ {\isacharparenleft}{\kern0pt}\isaconst{pgfC{\isadigit{2}}}\ {\isacharparenleft}{\kern0pt}\isactrlbold n\isavar{x}{\isacharparenright}{\kern0pt}{\isacharparenright}{\kern0pt}{\isacharparenright}{\kern0pt}}%
}%
\SNIP{Hybrids-Paper-Statements:thm:pgf2-fam-step-0}{%
\isakeywordONE{thm}\isamarkupfalse%
\ pgf{\isadigit{2}}{\isacharunderscore}{\kern0pt}fam{\isacharunderscore}{\kern0pt}step%
\isanewline%
}%
\SNIP{Hybrids-Paper-Statements:thm:pgf2-fam-step-1}{%
\isa{\isaconst{hstep}\ {\isacharparenleft}{\kern0pt}\isaconst{pgfFam{\isadigit{2}}}\ \isactrlbold {\isasymcdot}\ {\isacharparenleft}{\kern0pt}\isactrlbold n\isavar{x}{\isacharparenright}{\kern0pt}{\isacharparenright}{\kern0pt}\ {\isacharparenleft}{\kern0pt}\isaconst{hcMem}\ \isaconst{hcEmpty}\ {\isacharparenleft}{\kern0pt}\isaconst{pgfC{\isadigit{2}}}\ {\isacharparenleft}{\kern0pt}\isactrlbold n\isavar{x}{\isacharparenright}{\kern0pt}{\isacharparenright}{\kern0pt}{\isacharparenright}{\kern0pt}}%
}%
\SNIP{Hybrids-Paper-Statements:thm:pgf-adi-disj-prop-0}{%
\isakeywordONE{thm}\isamarkupfalse%
\ pgf{\isacharunderscore}{\kern0pt}adi{\isacharunderscore}{\kern0pt}disj{\isacharunderscore}{\kern0pt}prop%
\isanewline%
}%
\SNIP{Hybrids-Paper-Statements:thm:pgf-adi-disj-prop-1}{%
\isa{\isaconst{prf{\isacharunderscore}{\kern0pt}derives{\isachardot}{\kern0pt}entails}\ \isaconst{adi{\isacharunderscore}{\kern0pt}derives}\ {\isasymemptyset}\ {\isacharparenleft}{\kern0pt}\isavar{a}\ \isactrlbold {\isasymor}\ \isavar{b}{\isacharparenright}{\kern0pt}\ {\isasymLongrightarrow}\ \isaconst{prf{\isacharunderscore}{\kern0pt}derives{\isachardot}{\kern0pt}entails}\ \isaconst{adi{\isacharunderscore}{\kern0pt}derives}\ {\isasymemptyset}\ \isavar{a}\ {\isasymor}\ \isaconst{prf{\isacharunderscore}{\kern0pt}derives{\isachardot}{\kern0pt}entails}\ \isaconst{adi{\isacharunderscore}{\kern0pt}derives}\ {\isasymemptyset}\ \isavar{b}}%
}%
\SNIP{Hybrids-Paper-Statements:thm:pgf-adi-gstep-0}{%
\isakeywordONE{thm}\isamarkupfalse%
\ pgf{\isacharunderscore}{\kern0pt}adi{\isacharunderscore}{\kern0pt}gstep%
\isanewline%
}%
\SNIP{Hybrids-Paper-Statements:thm:pgf-adi-gstep-1}{%
\isa{\isaconst{gstep{\isacharunderscore}{\kern0pt}gfix}\ \isaconst{adi{\isacharunderscore}{\kern0pt}derives}}%
}%
\SNIP{Hybrids-Paper-Statements:thm:pgf-adi-inst-iga-0}{%
\isakeywordONE{thm}\isamarkupfalse%
\ pgf{\isacharunderscore}{\kern0pt}adi{\isacharunderscore}{\kern0pt}inst{\isacharunderscore}{\kern0pt}iga%
\isanewline%
}%
\SNIP{Hybrids-Paper-Statements:thm:pgf-adi-inst-iga-1}{%
\isa{{\isasymlbrakk}\isaconst{wft}\ \isavar{u}{\isacharsemicolon}{\kern0pt}\ \isaconst{Syntax{\isacharunderscore}{\kern0pt}Term{\isachardot}{\kern0pt}closed}\ \isavar{u}{\isacharsemicolon}{\kern0pt}\ \isaconst{omv}\ {\isacharparenleft}{\kern0pt}\isaconst{adiW}\ \isavar{F}\ \isavar{u}{\isacharparenright}{\kern0pt}\ {\isasymlbrace}\isaconst{True}{\isasymrbrace}{\isasymrbrakk}\ {\isasymLongrightarrow}\ \isaconst{prf{\isacharunderscore}{\kern0pt}derives{\isachardot}{\kern0pt}entails}\ \isaconst{gi{\isachardot}{\kern0pt}derives}\ {\isasymemptyset}\ {\isacharparenleft}{\kern0pt}\isavar{u}\ \isactrlbold {\isasymcdot}\ {\isacharparenleft}{\kern0pt}\isactrlbold n\isavar{n}{\isacharparenright}{\kern0pt}{\isacharparenright}{\kern0pt}}%
}%
\SNIP{Hybrids-Paper-Statements:thm:pgf-adi-no-fict-0}{%
\isakeywordONE{thm}\isamarkupfalse%
\ pgf{\isacharunderscore}{\kern0pt}adi{\isacharunderscore}{\kern0pt}no{\isacharunderscore}{\kern0pt}fict%
\isanewline%
}%
\SNIP{Hybrids-Paper-Statements:thm:pgf-adi-no-fict-1}{%
\isa{{\isasymnot}\ \isaconst{kst{\isacharunderscore}{\kern0pt}fict}\ {\isacharparenleft}{\kern0pt}\isaconst{prf{\isacharunderscore}{\kern0pt}derives{\isachardot}{\kern0pt}entails}\ \isaconst{adi{\isacharunderscore}{\kern0pt}derives}{\isacharparenright}{\kern0pt}\ \isavar{{\isasymphi}}}%
}%
\SNIP{Hybrids-Paper-Statements:thm:pgf-adi-not-all-witness-0}{%
\isakeywordONE{thm}\isamarkupfalse%
\ pgf{\isacharunderscore}{\kern0pt}adi{\isacharunderscore}{\kern0pt}not{\isacharunderscore}{\kern0pt}all{\isacharunderscore}{\kern0pt}witness%
\isanewline%
}%
\SNIP{Hybrids-Paper-Statements:thm:pgf-adi-not-all-witness-1}{%
\isa{\isaconst{prf{\isacharunderscore}{\kern0pt}derives{\isachardot}{\kern0pt}entails}\ \isaconst{adi{\isacharunderscore}{\kern0pt}derives}\ {\isasymemptyset}\ {\isacharparenleft}{\kern0pt}\isactrlbold {\isasymnot}\isactrlbold A\ \isactrlbold {\isasymcdot}\ \isavar{u}{\isacharparenright}{\kern0pt}\ {\isasymLongrightarrow}\ {\isasymexists}\isabound{n}{\isachardot}{\kern0pt}\ \isaconst{prf{\isacharunderscore}{\kern0pt}derives{\isachardot}{\kern0pt}entails}\ \isaconst{adi{\isacharunderscore}{\kern0pt}derives}\ {\isasymemptyset}\ {\isacharparenleft}{\kern0pt}\isactrlbold {\isasymnot}\isavar{u}\ \isactrlbold {\isasymcdot}\ {\isacharparenleft}{\kern0pt}\isactrlbold n\isabound{n}{\isacharparenright}{\kern0pt}{\isacharparenright}{\kern0pt}}%
}%
\SNIP{Hybrids-Paper-Statements:thm:pgf-adi-step-gowsjt-0}{%
\isakeywordONE{thm}\isamarkupfalse%
\ pgf{\isacharunderscore}{\kern0pt}adi{\isacharunderscore}{\kern0pt}step{\isacharunderscore}{\kern0pt}gowsjt%
\isanewline%
}%
\SNIP{Hybrids-Paper-Statements:thm:pgf-adi-step-gowsjt-1}{%
\isa{{\isasymlbrakk}\isaconst{adi{\isacharunderscore}{\kern0pt}step}\ \isavar{P}\ \isavar{H}\ \isavar{c}{\isacharsemicolon}{\kern0pt}\ \isaconst{prf{\isacharunderscore}{\kern0pt}derives{\isachardot}{\kern0pt}valid}\ \isaconst{adi{\isacharunderscore}{\kern0pt}derives}\ \isavar{P}{\isacharsemicolon}{\kern0pt}\ {\isasymAnd}\isabound{H{\isacharprime}{\kern0pt}}\ \isabound{c{\isacharprime}{\kern0pt}}{\isachardot}{\kern0pt}\ {\isasymlbrakk}\isavar{P}\ {\isasymC}{\isasymlbrakk}\isabound{H{\isacharprime}{\kern0pt}}\ {\isasymturnstile}\ \isabound{c{\isacharprime}{\kern0pt}}{\isasymrbrakk}{\isacharsemicolon}{\kern0pt}\ \isaconst{wfc}\ \isabound{H{\isacharprime}{\kern0pt}}{\isasymrbrakk}\ {\isasymLongrightarrow}\ \isaconst{gsem{\isachardot}{\kern0pt}gowsjt}\ \isaconst{adi{\isacharunderscore}{\kern0pt}derives}\ \isabound{H{\isacharprime}{\kern0pt}}\ \isabound{c{\isacharprime}{\kern0pt}}{\isacharsemicolon}{\kern0pt}\ \isaconst{wfc}\ \isavar{H}{\isasymrbrakk}\ {\isasymLongrightarrow}\ \isaconst{gsem{\isachardot}{\kern0pt}gowsjt}\ \isaconst{adi{\isacharunderscore}{\kern0pt}derives}\ \isavar{H}\ \isavar{c}}%
}%
\SNIP{Hybrids-Paper-Statements:thm:pgf-adrW-closed-0}{%
\isakeywordONE{thm}\isamarkupfalse%
\ pgf{\isacharunderscore}{\kern0pt}adrW{\isacharunderscore}{\kern0pt}closed%
\isanewline%
}%
\SNIP{Hybrids-Paper-Statements:thm:pgf-adrW-closed-1}{%
\isa{\isaconst{Syntax{\isacharunderscore}{\kern0pt}Term{\isachardot}{\kern0pt}closed}\ {\isacharparenleft}{\kern0pt}\isaconst{adrW}\ \isavar{F}\ \isavar{u}{\isacharparenright}{\kern0pt}}%
}%
\SNIP{Hybrids-Paper-Statements:thm:pgf-adr-cert-0}{%
\isakeywordONE{thm}\isamarkupfalse%
\ pgf{\isacharunderscore}{\kern0pt}adr{\isacharunderscore}{\kern0pt}cert%
\isanewline%
}%
\SNIP{Hybrids-Paper-Statements:thm:pgf-adr-cert-1}{%
\isa{{\isasymlbrakk}\isaconst{wft}\ \isavar{u}{\isacharsemicolon}{\kern0pt}\ \isaconst{Syntax{\isacharunderscore}{\kern0pt}Term{\isachardot}{\kern0pt}closed}\ \isavar{u}{\isacharsemicolon}{\kern0pt}\ \isaconst{gsem{\isachardot}{\kern0pt}gwosr}\ \isaconst{adr{\isacharunderscore}{\kern0pt}derives}\ \isavar{s}\ {\isacharparenleft}{\kern0pt}\isaconst{adrW}\ \isavar{F}\ \isavar{u}{\isacharparenright}{\kern0pt}\ {\isasymlbrace}\isaconst{True}{\isasymrbrace}{\isasymrbrakk}\ {\isasymLongrightarrow}\ {\isasymexists}\isabound{P}{\isachardot}{\kern0pt}\ \isaconst{prf{\isacharunderscore}{\kern0pt}derives{\isachardot}{\kern0pt}proves}\ \isaconst{adr{\isacharunderscore}{\kern0pt}derives}\ \isabound{P}\ {\isacharbraceleft}{\kern0pt}{\isacharbar}{\kern0pt}\isactrlbold v\isactrlsub {\isadigit{0}}\ \isactrlbold N{\isacharbar}{\kern0pt}{\isacharbraceright}{\kern0pt}\ {\isacharparenleft}{\kern0pt}{\isacharparenleft}{\kern0pt}{\isasymupharpoonleft}\isavar{u}{\isacharparenright}{\kern0pt}\ \isactrlbold {\isasymcdot}\ \isactrlbold v\isactrlsub {\isadigit{0}}{\isacharparenright}{\kern0pt}}%
}%
\SNIP{Hybrids-Paper-Statements:thm:pgf-adr-gstep-0}{%
\isakeywordONE{thm}\isamarkupfalse%
\ pgf{\isacharunderscore}{\kern0pt}adr{\isacharunderscore}{\kern0pt}gstep%
\isanewline%
}%
\SNIP{Hybrids-Paper-Statements:thm:pgf-adr-gstep-1}{%
\isa{\isaconst{GCalc{\isachardot}{\kern0pt}gstep}\ \isaconst{adr{\isacharunderscore}{\kern0pt}derives}}%
}%
\SNIP{Hybrids-Paper-Statements:thm:pgf-adr-inst-gwosr-0}{%
\isakeywordONE{thm}\isamarkupfalse%
\ pgf{\isacharunderscore}{\kern0pt}adr{\isacharunderscore}{\kern0pt}inst{\isacharunderscore}{\kern0pt}gwosr%
\isanewline%
}%
\SNIP{Hybrids-Paper-Statements:thm:pgf-adr-inst-gwosr-1}{%
\isa{{\isasymlbrakk}\isaconst{wft}\ \isavar{u}{\isacharsemicolon}{\kern0pt}\ \isaconst{Syntax{\isacharunderscore}{\kern0pt}Term{\isachardot}{\kern0pt}closed}\ \isavar{u}{\isacharsemicolon}{\kern0pt}\ \isaconst{gsem{\isachardot}{\kern0pt}gwosr}\ \isaconst{adr{\isacharunderscore}{\kern0pt}derives}\ \isavar{s}\ {\isacharparenleft}{\kern0pt}\isaconst{adrW}\ \isavar{F}\ \isavar{u}{\isacharparenright}{\kern0pt}\ {\isasymlbrace}\isaconst{True}{\isasymrbrace}{\isasymrbrakk}\ {\isasymLongrightarrow}\ {\isasymexists}\isabound{sn}{\isachardot}{\kern0pt}\ \isaconst{gsem{\isachardot}{\kern0pt}gwosr}\ \isaconst{adr{\isacharunderscore}{\kern0pt}derives}\ \isabound{sn}\ {\isacharparenleft}{\kern0pt}\isavar{u}\ \isactrlbold {\isasymcdot}\ {\isacharparenleft}{\kern0pt}\isactrlbold n\isavar{n}{\isacharparenright}{\kern0pt}{\isacharparenright}{\kern0pt}\ {\isasymlbrace}\isaconst{True}{\isasymrbrace}}%
}%
\SNIP{Hybrids-Paper-Statements:thm:pgf-adr-inst-rga-0}{%
\isakeywordONE{thm}\isamarkupfalse%
\ pgf{\isacharunderscore}{\kern0pt}adr{\isacharunderscore}{\kern0pt}inst{\isacharunderscore}{\kern0pt}rga%
\isanewline%
}%
\SNIP{Hybrids-Paper-Statements:thm:pgf-adr-inst-rga-1}{%
\isa{{\isasymlbrakk}\isaconst{wft}\ \isavar{u}{\isacharsemicolon}{\kern0pt}\ \isaconst{Syntax{\isacharunderscore}{\kern0pt}Term{\isachardot}{\kern0pt}closed}\ \isavar{u}{\isacharsemicolon}{\kern0pt}\ \isaconst{omv}\ {\isacharparenleft}{\kern0pt}\isaconst{adrW}\ \isavar{F}\ \isavar{u}{\isacharparenright}{\kern0pt}\ {\isasymlbrace}\isaconst{True}{\isasymrbrace}{\isasymrbrakk}\ {\isasymLongrightarrow}\ {\isasymemptyset}\ {\isasymturnstile}\ \isavar{u}\ \isactrlbold {\isasymcdot}\ {\isacharparenleft}{\kern0pt}\isactrlbold n\isavar{n}{\isacharparenright}{\kern0pt}}%
}%
\SNIP{Hybrids-Paper-Statements:thm:pgf-adr-step-gowsjt-0}{%
\isakeywordONE{thm}\isamarkupfalse%
\ pgf{\isacharunderscore}{\kern0pt}adr{\isacharunderscore}{\kern0pt}step{\isacharunderscore}{\kern0pt}gowsjt%
\isanewline%
}%
\SNIP{Hybrids-Paper-Statements:thm:pgf-adr-step-gowsjt-1}{%
\isa{{\isasymlbrakk}\isaconst{adr{\isacharunderscore}{\kern0pt}step}\ \isavar{P}\ \isavar{H}\ \isavar{c}{\isacharsemicolon}{\kern0pt}\ \isaconst{prf{\isacharunderscore}{\kern0pt}derives{\isachardot}{\kern0pt}valid}\ \isaconst{adr{\isacharunderscore}{\kern0pt}derives}\ \isavar{P}{\isacharsemicolon}{\kern0pt}\ {\isasymAnd}\isabound{H{\isacharprime}{\kern0pt}}\ \isabound{c{\isacharprime}{\kern0pt}}{\isachardot}{\kern0pt}\ {\isasymlbrakk}\isavar{P}\ {\isasymC}{\isasymlbrakk}\isabound{H{\isacharprime}{\kern0pt}}\ {\isasymturnstile}\ \isabound{c{\isacharprime}{\kern0pt}}{\isasymrbrakk}{\isacharsemicolon}{\kern0pt}\ \isaconst{wfc}\ \isabound{H{\isacharprime}{\kern0pt}}{\isasymrbrakk}\ {\isasymLongrightarrow}\ \isaconst{gsem{\isachardot}{\kern0pt}gowsjt}\ \isaconst{adr{\isacharunderscore}{\kern0pt}derives}\ \isabound{H{\isacharprime}{\kern0pt}}\ \isabound{c{\isacharprime}{\kern0pt}}{\isacharsemicolon}{\kern0pt}\ \isaconst{wfc}\ \isavar{H}{\isasymrbrakk}\ {\isasymLongrightarrow}\ \isaconst{gsem{\isachardot}{\kern0pt}gowsjt}\ \isaconst{adr{\isacharunderscore}{\kern0pt}derives}\ \isavar{H}\ \isavar{c}}%
}%
\SNIP{Hybrids-Paper-Statements:thm:pgf-ofam-step-0}{%
\isakeywordONE{thm}\isamarkupfalse%
\ pgf{\isacharunderscore}{\kern0pt}ofam{\isacharunderscore}{\kern0pt}step%
\isanewline%
}%
\SNIP{Hybrids-Paper-Statements:thm:pgf-ofam-step-1}{%
\isa{\isaconst{wft}\ \isavar{j}\ {\isasymLongrightarrow}\ \isaconst{hstep}\ {\isacharparenleft}{\kern0pt}\isaconst{ofam}\ \isavar{x}\ \isactrlbold {\isasymcdot}\ \isavar{j}{\isacharparenright}{\kern0pt}\ {\isacharparenleft}{\kern0pt}\isaconst{cmp}\ \isaconst{sfiApp}\ \isactrlbold {\isasymcdot}\ {\isacharparenleft}{\kern0pt}\isactrlbold n{\isasymlangle}\isavar{x}{\isacharcomma}{\kern0pt}\isavar{x}{\isasymrangle}{\isacharparenright}{\kern0pt}\ \isactrlbold {\isasymcdot}\ \isavar{j}\ \isactrlbold {\isacharequal}{\kern0pt}\ \isactrlbold {\isadigit{0}}{\isacharparenright}{\kern0pt}}%
}%
\SNIP{Hybrids-Paper-Statements:thm:renp-ent-ouniv-0}{%
\isakeywordONE{thm}\isamarkupfalse%
\ renp{\isacharunderscore}{\kern0pt}ent{\isacharunderscore}{\kern0pt}ouniv%
\isanewline%
}%
\SNIP{Hybrids-Paper-Statements:thm:renp-ent-ouniv-1}{%
\isa{\isaconst{renp}\ {\isacharparenleft}{\kern0pt}{\isasymlambda}\isabound{z}{\isachardot}{\kern0pt}\ \isavar{ent}\ {\isacharparenleft}{\kern0pt}\isaconst{decode}\ {\isacharparenleft}{\kern0pt}\isaconst{cpx}\ \isabound{z}{\isacharparenright}{\kern0pt}{\isacharparenright}{\kern0pt}\ {\isacharparenleft}{\kern0pt}\isaconst{decode}\ {\isacharparenleft}{\kern0pt}\isaconst{cpy}\ \isabound{z}{\isacharparenright}{\kern0pt}{\isacharparenright}{\kern0pt}{\isacharparenright}{\kern0pt}\ {\isasymLongrightarrow}\ \isaconst{renp}\ {\isacharparenleft}{\kern0pt}{\isasymlambda}\isabound{x}{\isachardot}{\kern0pt}\ \isavar{ent}\ {\isasymemptyset}\ {\isacharparenleft}{\kern0pt}\isaconst{ouniv}\ \isabound{x}{\isacharparenright}{\kern0pt}{\isacharparenright}{\kern0pt}}%
}%
\SNIP{Hybrids-Paper-Statements:thm:omv-ouniv-iff-0}{%
\isakeywordONE{thm}\isamarkupfalse%
\ omv{\isacharunderscore}{\kern0pt}ouniv{\isacharunderscore}{\kern0pt}iff%
\isanewline%
}%
\SNIP{Hybrids-Paper-Statements:thm:omv-ouniv-iff-1}{%
\isa{\isaconst{omv}\ {\isacharparenleft}{\kern0pt}\isaconst{ouniv}\ \isavar{x}{\isacharparenright}{\kern0pt}\ {\isasymlbrace}\isaconst{True}{\isasymrbrace}\ {\isacharequal}{\kern0pt}\ {\isacharparenleft}{\kern0pt}\isavar{x}\ {\isasymin}\ {\isacharminus}{\kern0pt}\ \isaconst{diagK}{\isacharparenright}{\kern0pt}}%
}%
\SNIP{Hybrids-Paper-Statements:thm:rku-read-rim-host-top-0}{%
\isakeywordONE{thm}\isamarkupfalse%
\ rku{\isacharunderscore}{\kern0pt}read{\isacharunderscore}{\kern0pt}rim{\isacharunderscore}{\kern0pt}host{\isacharunderscore}{\kern0pt}top%
\isanewline%
}%
\SNIP{Hybrids-Paper-Statements:thm:rku-read-rim-host-top-1}{%
\isa{\isaconst{rim{\isacharunderscore}{\kern0pt}host{\isacharunderscore}{\kern0pt}top}\ {\isacharparenleft}{\kern0pt}\isaconst{wftx}\ \isaconst{rku{\isacharunderscore}{\kern0pt}E}{\isacharparenright}{\kern0pt}\ {\isacharparenleft}{\kern0pt}\isaconst{hstepx}\ \isaconst{rku{\isacharunderscore}{\kern0pt}E}{\isacharparenright}{\kern0pt}\ {\isacharparenleft}{\kern0pt}\isaconst{prf{\isacharunderscore}{\kern0pt}derives{\isachardot}{\kern0pt}entails}\ {\isacharparenleft}{\kern0pt}\isaconst{sri{\isacharunderscore}{\kern0pt}host{\isachardot}{\kern0pt}sri{\isacharunderscore}{\kern0pt}derives}\ \isaconst{rku{\isacharunderscore}{\kern0pt}E}\ \isaconst{rku{\isacharunderscore}{\kern0pt}ar}\ \isaconst{rku{\isacharunderscore}{\kern0pt}ante}\ \isaconst{sri{\isacharunderscore}{\kern0pt}noX}\ {\isacharparenleft}{\kern0pt}{\isasymlambda}{\isacharunderscore}{\kern0pt}\ {\isacharunderscore}{\kern0pt}{\isachardot}{\kern0pt}\ {\isacharbrackleft}{\kern0pt}{\isacharbrackright}{\kern0pt}{\isacharparenright}{\kern0pt}{\isacharparenright}{\kern0pt}{\isacharparenright}{\kern0pt}\ \isaconst{rku{\isacharunderscore}{\kern0pt}impU}}%
}%
\SNIP{Hybrids-Paper-Statements:thm:sri-host-empty-0}{%
\isakeywordONE{thm}\isamarkupfalse%
\ sri{\isacharunderscore}{\kern0pt}host{\isacharunderscore}{\kern0pt}empty%
\isanewline%
}%
\SNIP{Hybrids-Paper-Statements:thm:sri-host-empty-1}{%
\isa{\isaconst{sri{\isacharunderscore}{\kern0pt}host}\ \isaconst{sri{\isacharunderscore}{\kern0pt}nlt}\ \isaconst{sri{\isacharunderscore}{\kern0pt}nR}\ {\isacharbraceleft}{\kern0pt}{\isacharbraceright}{\kern0pt}\ \isavar{ar}\ \isavar{lv}\ \isavar{ante}\ \isaconst{sri{\isacharunderscore}{\kern0pt}noX}}%
}%
\SNIP{Hybrids-Paper-Statements:thm:sri-host-tiny-0}{%
\isakeywordONE{thm}\isamarkupfalse%
\ sri{\isacharunderscore}{\kern0pt}host{\isacharunderscore}{\kern0pt}tiny%
\isanewline%
}%
\SNIP{Hybrids-Paper-Statements:thm:sri-host-tiny-1}{%
\isa{\isaconst{sri{\isacharunderscore}{\kern0pt}host}\ \isaconst{sri{\isacharunderscore}{\kern0pt}nlt}\ \isaconst{sri{\isacharunderscore}{\kern0pt}nR}\ {\isacharbraceleft}{\kern0pt}{\isadigit{1}}{\isadigit{0}}{\isacharbraceright}{\kern0pt}\ {\isacharparenleft}{\kern0pt}{\isasymlambda}{\isacharunderscore}{\kern0pt}{\isachardot}{\kern0pt}\ {\isadigit{1}}{\isacharparenright}{\kern0pt}\ {\isacharparenleft}{\kern0pt}{\isasymlambda}{\isacharunderscore}{\kern0pt}{\isachardot}{\kern0pt}\ {\isadigit{0}}{\isacharparenright}{\kern0pt}\ \isaconst{sri{\isacharunderscore}{\kern0pt}tiny{\isacharunderscore}{\kern0pt}ante}\ \isaconst{sri{\isacharunderscore}{\kern0pt}noX}}%
}%
\SNIP{Hybrids-Paper-Statements:thm:sri-host-two-0}{%
\isakeywordONE{thm}\isamarkupfalse%
\ sri{\isacharunderscore}{\kern0pt}host{\isacharunderscore}{\kern0pt}two%
\isanewline%
}%
\SNIP{Hybrids-Paper-Statements:thm:sri-host-two-1}{%
\isa{\isaconst{sri{\isacharunderscore}{\kern0pt}host}\ \isaconst{sri{\isacharunderscore}{\kern0pt}nlt}\ \isaconst{sri{\isacharunderscore}{\kern0pt}nR}\ {\isacharbraceleft}{\kern0pt}{\isadigit{1}}{\isadigit{0}}{\isacharcomma}{\kern0pt}\ {\isadigit{1}}{\isadigit{1}}{\isacharbraceright}{\kern0pt}\ {\isacharparenleft}{\kern0pt}{\isasymlambda}{\isacharunderscore}{\kern0pt}{\isachardot}{\kern0pt}\ {\isadigit{1}}{\isacharparenright}{\kern0pt}\ \isaconst{sri{\isacharunderscore}{\kern0pt}two{\isacharunderscore}{\kern0pt}lv}\ \isaconst{sri{\isacharunderscore}{\kern0pt}two{\isacharunderscore}{\kern0pt}ante}\ \isaconst{sri{\isacharunderscore}{\kern0pt}noX}}%
}%
\SNIP{Hybrids-Paper-Statements:thm:rga-complete-open-0}{%
\isakeywordONE{thm}\isamarkupfalse%
\ rga{\isacharunderscore}{\kern0pt}complete{\isacharunderscore}{\kern0pt}open%
\isanewline%
}%
\SNIP{Hybrids-Paper-Statements:thm:rga-complete-open-1}{%
\isa{{\isasymlbrakk}\isaconst{wft}\ \isavar{c}{\isacharsemicolon}{\kern0pt}\ \isaconst{osr}\ \isavar{s}\ \isavar{c}\ {\isasymlbrace}\isaconst{True}{\isasymrbrace}{\isasymrbrakk}\ {\isasymLongrightarrow}\ {\isasymemptyset}\ {\isasymturnstile}\ \isavar{c}}%
}%
\SNIP{Hybrids-Paper-Statements:thm:rga-consistent-0}{%
\isakeywordONE{thm}\isamarkupfalse%
\ rga{\isacharunderscore}{\kern0pt}consistent%
\isanewline%
}%
\SNIP{Hybrids-Paper-Statements:thm:rga-consistent-1}{%
\isa{{\isasymlbrakk}{\isasymemptyset}\ {\isasymturnstile}\ \isavar{c}{\isacharsemicolon}{\kern0pt}\ {\isasymemptyset}\ {\isasymturnstile}\ \isactrlbold {\isasymnot}\isavar{c}{\isasymrbrakk}\ {\isasymLongrightarrow}\ \isaconst{False}}%
}%
\SNIP{Hybrids-Paper-Statements:thm:rga-derives-gzf-0}{%
\isakeywordONE{thm}\isamarkupfalse%
\ rga{\isacharunderscore}{\kern0pt}derives{\isacharunderscore}{\kern0pt}gzf%
\isanewline%
}%
\SNIP{Hybrids-Paper-Statements:thm:rga-derives-gzf-1}{%
\isa{{\isasymlbrakk}\isavar{P}\ {\isasymD}{\isasymlbrakk}\isavar{{\isasymGamma}}\ {\isasymturnstile}\ \isavar{c}{\isasymrbrakk}{\isacharsemicolon}{\kern0pt}\ {\isasymAnd}\isabound{G}\ \isabound{d}{\isachardot}{\kern0pt}\ \isavar{P}\ {\isasymC}{\isasymlbrakk}\isabound{G}\ {\isasymturnstile}\ \isabound{d}{\isasymrbrakk}\ {\isasymLongrightarrow}\ \isaconst{gzf{\isacharunderscore}{\kern0pt}ent}\ \isavar{gp}\ \isabound{G}\ \isabound{d}{\isasymrbrakk}\ {\isasymLongrightarrow}\ \isaconst{gzf{\isacharunderscore}{\kern0pt}ent}\ \isavar{gp}\ \isavar{{\isasymGamma}}\ \isavar{c}}%
}%
\SNIP{Hybrids-Paper-Statements:thm:rga-entails-re-0}{%
\isakeywordONE{thm}\isamarkupfalse%
\ rga{\isacharunderscore}{\kern0pt}entails{\isacharunderscore}{\kern0pt}re%
\isanewline%
}%
\SNIP{Hybrids-Paper-Statements:thm:rga-entails-re-1}{%
\isa{\isaconst{renp}\ {\isacharparenleft}{\kern0pt}{\isasymlambda}\isabound{z}{\isachardot}{\kern0pt}\ \isaconst{decode}\ {\isacharparenleft}{\kern0pt}\isaconst{cpx}\ \isabound{z}{\isacharparenright}{\kern0pt}\ {\isasymturnstile}\ \isaconst{decode}\ {\isacharparenleft}{\kern0pt}\isaconst{cpy}\ \isabound{z}{\isacharparenright}{\kern0pt}{\isacharparenright}{\kern0pt}}%
}%
\SNIP{Hybrids-Paper-Statements:thm:rga-goedel2-0}{%
\isakeywordONE{thm}\isamarkupfalse%
\ rga{\isacharunderscore}{\kern0pt}goedel{\isadigit{2}}%
\isanewline%
}%
\SNIP{Hybrids-Paper-Statements:thm:rga-goedel2-1}{%
\isa{{\isasymnot}\ {\isasymemptyset}\ {\isasymturnstile}\ \isaconst{ConRGA}}%
}%
\SNIP{Hybrids-Paper-Statements:thm:rga-gsem-sound-0}{%
\isakeywordONE{thm}\isamarkupfalse%
\ rga{\isacharunderscore}{\kern0pt}gsem{\isacharunderscore}{\kern0pt}sound%
\isanewline%
}%
\SNIP{Hybrids-Paper-Statements:thm:rga-gsem-sound-1}{%
\isa{\isaconst{gsem{\isacharunderscore}{\kern0pt}sound}\ \isaconst{derives}\ {\isacharparenleft}{\kern0pt}{\isasymlambda}{\isacharunderscore}{\kern0pt}\ {\isacharunderscore}{\kern0pt}\ {\isacharunderscore}{\kern0pt}{\isachardot}{\kern0pt}\ \isaconst{False}{\isacharparenright}{\kern0pt}}%
}%
\SNIP{Hybrids-Paper-Statements:thm:rga-not-all-witness-0}{%
\isakeywordONE{thm}\isamarkupfalse%
\ rga{\isacharunderscore}{\kern0pt}not{\isacharunderscore}{\kern0pt}all{\isacharunderscore}{\kern0pt}witness%
\isanewline%
}%
\SNIP{Hybrids-Paper-Statements:thm:rga-not-all-witness-1}{%
\isa{{\isasymemptyset}\ {\isasymturnstile}\ \isactrlbold {\isasymnot}\isactrlbold A\ \isactrlbold {\isasymcdot}\ \isavar{u}\ {\isasymLongrightarrow}\ {\isasymexists}\isabound{n}{\isachardot}{\kern0pt}\ {\isasymemptyset}\ {\isasymturnstile}\ \isactrlbold {\isasymnot}\isavar{u}\ \isactrlbold {\isasymcdot}\ {\isacharparenleft}{\kern0pt}\isactrlbold n\isabound{n}{\isacharparenright}{\kern0pt}}%
}%
\SNIP{Hybrids-Paper-Statements:thm:rga-omega-sound-0}{%
\isakeywordONE{thm}\isamarkupfalse%
\ rga{\isacharunderscore}{\kern0pt}omega{\isacharunderscore}{\kern0pt}sound%
\isanewline%
}%
\SNIP{Hybrids-Paper-Statements:thm:rga-omega-sound-1}{%
\isa{{\isasymlbrakk}\isavar{{\isasymGamma}}\ {\isasymturnstile}\ \isavar{c}{\isacharsemicolon}{\kern0pt}\ \isaconst{wfc}\ \isavar{{\isasymGamma}}{\isacharsemicolon}{\kern0pt}\ {\isasymAnd}\isabound{g}{\isachardot}{\kern0pt}\ \isabound{g}\ {\isacharbar}{\kern0pt}{\isasymin}{\isacharbar}{\kern0pt}\ \isavar{{\isasymGamma}}\ {\isasymLongrightarrow}\ \isaconst{omv}\ \isabound{g}\ {\isasymlbrace}\isaconst{True}{\isasymrbrace}{\isasymrbrakk}\ {\isasymLongrightarrow}\ \isaconst{omv}\ \isavar{c}\ {\isasymlbrace}\isaconst{True}{\isasymrbrace}}%
}%
\SNIP{Hybrids-Paper-Statements:thm:rga-ouniv-not-decided-0}{%
\isakeywordONE{thm}\isamarkupfalse%
\ rga{\isacharunderscore}{\kern0pt}ouniv{\isacharunderscore}{\kern0pt}not{\isacharunderscore}{\kern0pt}decided%
\isanewline%
}%
\SNIP{Hybrids-Paper-Statements:thm:rga-ouniv-not-decided-1}{%
\isa{{\isasymexists}\isabound{x}{\isachardot}{\kern0pt}\ \isabound{x}\ {\isasymin}\ {\isacharminus}{\kern0pt}\ \isaconst{diagK}\ {\isasymand}\ {\isasymnot}\ {\isasymemptyset}\ {\isasymturnstile}\ \isactrlbold A\ \isactrlbold {\isasymcdot}\ \isaconst{ofam}\ \isabound{x}\ \isactrlbold B}%
}%
\SNIP{Hybrids-Paper-Statements:thm:rga-provable-omv-0}{%
\isakeywordONE{thm}\isamarkupfalse%
\ rga{\isacharunderscore}{\kern0pt}provable{\isacharunderscore}{\kern0pt}omv%
\isanewline%
}%
\SNIP{Hybrids-Paper-Statements:thm:rga-provable-omv-1}{%
\isa{{\isasymemptyset}\ {\isasymturnstile}\ \isavar{c}\ {\isasymLongrightarrow}\ \isaconst{omv}\ \isavar{c}\ {\isasymlbrace}\isaconst{True}{\isasymrbrace}}%
}%
\SNIP{Hybrids-Paper-Statements:thm:rga-sound-0}{%
\isakeywordONE{thm}\isamarkupfalse%
\ rga{\isacharunderscore}{\kern0pt}sound%
\isanewline%
}%
\SNIP{Hybrids-Paper-Statements:thm:rga-sound-1}{%
\isa{\isavar{{\isasymGamma}}\ {\isasymturnstile}\ \isavar{c}\ {\isasymLongrightarrow}\ \isaconst{rjt}\ \isavar{{\isasymGamma}}\ \isavar{c}}%
}%
\SNIP{Hybrids-Paper-Statements:thm:rga-stage-sound-closed-WWW-0}{%
\isakeywordONE{thm}\isamarkupfalse%
\ rga{\isacharunderscore}{\kern0pt}stage{\isacharunderscore}{\kern0pt}sound{\isacharunderscore}{\kern0pt}closed{\isacharunderscore}{\kern0pt}WWW%
\isanewline%
}%
\SNIP{Hybrids-Paper-Statements:thm:rga-stage-sound-closed-WWW-1}{%
\isa{{\isasymemptyset}\ {\isasymturnstile}\ \isavar{c}\ {\isasymLongrightarrow}\ {\isasymexists}\isabound{s}{\isachardot}{\kern0pt}\ \isaconst{veb{\isacharunderscore}{\kern0pt}valid}\ \isabound{s}\ {\isasymand}\ \isaconst{veb{\isacharunderscore}{\kern0pt}lt}\ \isabound{s}\ \isaconst{vWWW}\ {\isasymand}\ \isaconst{omvS}\ \isabound{s}\ \isavar{c}\ {\isasymlbrace}\isaconst{True}{\isasymrbrace}}%
}%
\SNIP{Hybrids-Paper-Statements:thm:rs-ne01-0}{%
\isakeywordONE{thm}\isamarkupfalse%
\ rs{\isacharunderscore}{\kern0pt}ne{\isadigit{0}}{\isadigit{1}}%
\isanewline%
}%
\SNIP{Hybrids-Paper-Statements:thm:rs-ne01-1}{%
\isa{\isavar{{\isasymGamma}}\ {\isasymturnstile}\ \isactrlbold {\isasymnot}\isactrlbold {\isadigit{0}}\ \isactrlbold {\isacharequal}{\kern0pt}\ \isactrlbold n\isaconst{Suc}\ {\isadigit{0}}}%
}%
\SNIP{Hybrids-Paper-Statements:thm:sgm-pg0-iff-0}{%
\isakeywordONE{thm}\isamarkupfalse%
\ sgm{\isacharunderscore}{\kern0pt}pg{\isadigit{0}}{\isacharunderscore}{\kern0pt}iff%
\isanewline%
}%
\SNIP{Hybrids-Paper-Statements:thm:sgm-pg0-iff-1}{%
\isa{{\isasymlbrakk}\isaconst{gsem}\ \isavar{S}{\isacharsemicolon}{\kern0pt}\ \isaconst{n{\isadigit{2}}pr}\ {\isacharparenleft}{\kern0pt}{\isasymlambda}\isabound{x}\ \isabound{y}{\isachardot}{\kern0pt}\ {\isasymlbrace}\isaconst{try{\isacharunderscore}{\kern0pt}rule}\ \isavar{S}\ \isabound{x}\ \isabound{y}{\isasymrbrace}{\isacharparenright}{\kern0pt}{\isasymrbrakk}\ {\isasymLongrightarrow}\ \isaconst{sgm{\isacharunderscore}{\kern0pt}pg{\isadigit{0}}}\ \isavar{S}\ {\isacharequal}{\kern0pt}\ {\isacharparenleft}{\kern0pt}{\isasymexists}\isabound{X{\isacharprime}{\kern0pt}}{\isachardot}{\kern0pt}\ \isaconst{gsem{\isacharunderscore}{\kern0pt}sound}\ \isavar{S}\ \isabound{X{\isacharprime}{\kern0pt}}{\isacharparenright}{\kern0pt}}%
}%
\SNIP{Hybrids-Paper-Statements:thm:sri-bad-conds-0}{%
\isakeywordONE{thm}\isamarkupfalse%
\ sri{\isacharunderscore}{\kern0pt}bad{\isacharunderscore}{\kern0pt}conds%
\isanewline%
}%
\SNIP{Hybrids-Paper-Statements:thm:sri-bad-conds-1}{%
\isa{\isavar{k}\ {\isasymin}\ {\isacharbraceleft}{\kern0pt}{\isadigit{1}}{\isadigit{0}}{\isacharbraceright}{\kern0pt}\ {\isasymLongrightarrow}\ {\isadigit{1}}{\isadigit{0}}\ {\isasymle}\ \isavar{k}\isasep\isanewline%
}%
\SNIP{Hybrids-Paper-Statements:thm:sri-bad-conds-2}{%
{\isasymlbrakk}\isavar{k}\ {\isasymin}\ {\isacharbraceleft}{\kern0pt}{\isadigit{1}}{\isadigit{0}}{\isacharbraceright}{\kern0pt}{\isacharsemicolon}{\kern0pt}\ \isaconst{length}\ \isavar{ts}\ {\isacharequal}{\kern0pt}\ {\isadigit{1}}{\isasymrbrakk}\ {\isasymLongrightarrow}\ \isavar{{\isasymsigma}}\ {\isasymdownharpoonleft}\ \isaconst{sri{\isacharunderscore}{\kern0pt}bad{\isacharunderscore}{\kern0pt}ante}\ \isavar{k}\ \isavar{ts}\ {\isacharequal}{\kern0pt}\ \isaconst{sri{\isacharunderscore}{\kern0pt}bad{\isacharunderscore}{\kern0pt}ante}\ \isavar{k}\ {\isacharparenleft}{\kern0pt}\isaconst{map}\ {\isacharparenleft}{\kern0pt}{\isacharparenleft}{\kern0pt}{\isasymdownharpoonleft}{\isacharparenright}{\kern0pt}\ \isavar{{\isasymsigma}}{\isacharparenright}{\kern0pt}\ \isavar{ts}{\isacharparenright}{\kern0pt}\isasep\isanewline%
}%
\SNIP{Hybrids-Paper-Statements:thm:sri-bad-conds-3}{%
{\isasymlbrakk}\isavar{k}\ {\isasymin}\ {\isacharbraceleft}{\kern0pt}{\isadigit{1}}{\isadigit{0}}{\isacharbraceright}{\kern0pt}{\isacharsemicolon}{\kern0pt}\ \isaconst{length}\ \isavar{ts}\ {\isacharequal}{\kern0pt}\ {\isadigit{1}}{\isacharsemicolon}{\kern0pt}\ {\isasymforall}\isabound{t}{\isasymin}\isaconst{set}\ \isavar{ts}{\isachardot}{\kern0pt}\ \isaconst{wftx}\ {\isacharbraceleft}{\kern0pt}{\isadigit{1}}{\isadigit{0}}{\isacharbraceright}{\kern0pt}\ \isabound{t}{\isasymrbrakk}\ {\isasymLongrightarrow}\ \isaconst{wftx}\ {\isacharbraceleft}{\kern0pt}{\isadigit{1}}{\isadigit{0}}{\isacharbraceright}{\kern0pt}\ {\isacharparenleft}{\kern0pt}\isaconst{sri{\isacharunderscore}{\kern0pt}bad{\isacharunderscore}{\kern0pt}ante}\ \isavar{k}\ \isavar{ts}{\isacharparenright}{\kern0pt}\isasep\isanewline%
}%
\SNIP{Hybrids-Paper-Statements:thm:sri-bad-conds-4}{%
{\isasymlbrakk}\isaconst{set}\ \isavar{P}\ {\isasymsubseteq}\ \isaconst{set}\ \isavar{P{\isacharprime}{\kern0pt}}{\isacharsemicolon}{\kern0pt}\ \isaconst{sri{\isacharunderscore}{\kern0pt}noX}\ \isavar{P}\ \isavar{{\isasymGamma}}\ \isavar{c}{\isasymrbrakk}\ {\isasymLongrightarrow}\ \isaconst{sri{\isacharunderscore}{\kern0pt}noX}\ \isavar{P{\isacharprime}{\kern0pt}}\ \isavar{{\isasymGamma}}\ \isavar{c}\isasep\isanewline%
}%
\SNIP{Hybrids-Paper-Statements:thm:sri-bad-conds-5}{%
\isaconst{sri{\isacharunderscore}{\kern0pt}noX}\ \isavar{P}\ \isavar{{\isasymGamma}}\ \isavar{c}\ {\isasymLongrightarrow}\ \isaconst{wftx}\ {\isacharbraceleft}{\kern0pt}{\isadigit{1}}{\isadigit{0}}{\isacharbraceright}{\kern0pt}\ \isavar{c}}%
}%
\SNIP{Hybrids-Paper-Statements:thm:tc-SC-proves-transfer-0}{%
\isakeywordONE{thm}\isamarkupfalse%
\ tc{\isacharunderscore}{\kern0pt}SC{\isacharunderscore}{\kern0pt}proves{\isacharunderscore}{\kern0pt}transfer%
\isanewline%
}%
\SNIP{Hybrids-Paper-Statements:thm:tc-SC-proves-transfer-1}{%
\isa{{\isasymlbrakk}\isaconst{PSati}\ {\isasymin}\ \isavar{gp}{\isacharsemicolon}{\kern0pt}\ \isaconst{PInf}\ {\isasymin}\ \isavar{gp}{\isacharsemicolon}{\kern0pt}\ \isaconst{PFound}\ {\isasymin}\ \isavar{gp}{\isacharsemicolon}{\kern0pt}\ \isaconst{prf{\isacharunderscore}{\kern0pt}derives{\isachardot}{\kern0pt}proves}\ {\isacharparenleft}{\kern0pt}\isaconst{gx{\isacharunderscore}{\kern0pt}zder}\ {\isacharparenleft}{\kern0pt}{\isasymlambda}{\isacharunderscore}{\kern0pt}{\isachardot}{\kern0pt}\ \isaconst{True}{\isacharparenright}{\kern0pt}\ {\isacharparenleft}{\kern0pt}{\isasymlambda}\isabound{c}{\isachardot}{\kern0pt}\ \isaconst{zf{\isacharunderscore}{\kern0pt}syntax{\isachardot}{\kern0pt}zf{\isacharunderscore}{\kern0pt}axiom}\ {\isasymlbrace}\isaconst{roNot}{\isasymrbrace}\ {\isasymlbrace}\isaconst{roOr}{\isasymrbrace}\ {\isasymlbrace}\isaconst{roEq}{\isasymrbrace}\ {\isadigit{1}}{\isadigit{0}}\ {\isadigit{1}}{\isadigit{1}}\ \isavar{wac}\ \isabound{c}\ {\isasymor}\ \isaconst{tcAx}\ \isabound{c}{\isacharparenright}{\kern0pt}{\isacharparenright}{\kern0pt}\ \isavar{P}\ {\isacharbraceleft}{\kern0pt}{\isacharbar}{\kern0pt}{\isacharbar}{\kern0pt}{\isacharbraceright}{\kern0pt}\ {\isacharparenleft}{\kern0pt}\isactrlbold {\isasymnot}\isactrlbold v\isactrlsub {\isadigit{0}}\ \isactrlbold {\isacharequal}{\kern0pt}\ \isactrlbold v\isactrlsub {\isadigit{0}}{\isacharparenright}{\kern0pt}{\isacharsemicolon}{\kern0pt}\ \isaconst{zf{\isacharunderscore}{\kern0pt}syntax{\isachardot}{\kern0pt}zz{\isacharunderscore}{\kern0pt}xwf{\isacharunderscore}{\kern0pt}prf}\ {\isasymlbrace}\isaconst{roNot}{\isasymrbrace}\ {\isasymlbrace}\isaconst{roOr}{\isasymrbrace}\ {\isasymlbrace}\isaconst{roEq}{\isasymrbrace}\ {\isadigit{1}}{\isadigit{0}}\ {\isadigit{1}}{\isadigit{1}}\ {\isacharbraceleft}{\kern0pt}{\isadigit{2}}{\isadigit{4}}{\isacharbraceright}{\kern0pt}\ {\isacharparenleft}{\kern0pt}{\isasymlambda}{\isacharunderscore}{\kern0pt}{\isachardot}{\kern0pt}\ {\isadigit{2}}{\isacharparenright}{\kern0pt}\ \isavar{P}{\isasymrbrakk}\ {\isasymLongrightarrow}\ {\isasymexists}\isabound{Q}{\isachardot}{\kern0pt}\ \isaconst{prf{\isacharunderscore}{\kern0pt}derives{\isachardot}{\kern0pt}proves}\ {\isacharparenleft}{\kern0pt}\isaconst{gzf{\isacharunderscore}{\kern0pt}derives}\ \isavar{gp}{\isacharparenright}{\kern0pt}\ \isabound{Q}\ {\isacharbraceleft}{\kern0pt}{\isacharbar}{\kern0pt}{\isacharbar}{\kern0pt}{\isacharbraceright}{\kern0pt}\ {\isacharparenleft}{\kern0pt}\isactrlbold {\isadigit{0}}\ \isactrlbold {\isacharequal}{\kern0pt}\ \isactrlbold {\isadigit{1}}{\isacharparenright}{\kern0pt}}%
}%
\SNIP{Hybrids-Paper-Statements:thm:tu-truth-proves-transfer-0}{%
\isakeywordONE{thm}\isamarkupfalse%
\ tu{\isacharunderscore}{\kern0pt}truth{\isacharunderscore}{\kern0pt}proves{\isacharunderscore}{\kern0pt}transfer%
\isanewline%
}%
\SNIP{Hybrids-Paper-Statements:thm:tu-truth-proves-transfer-1}{%
\isa{{\isasymlbrakk}\isaconst{PSati}\ {\isasymin}\ \isavar{gp}{\isacharsemicolon}{\kern0pt}\ \isaconst{PInf}\ {\isasymin}\ \isavar{gp}{\isacharsemicolon}{\kern0pt}\ \isaconst{PFound}\ {\isasymin}\ \isavar{gp}{\isacharsemicolon}{\kern0pt}\ \isaconst{prf{\isacharunderscore}{\kern0pt}derives{\isachardot}{\kern0pt}proves}\ {\isacharparenleft}{\kern0pt}\isaconst{gx{\isacharunderscore}{\kern0pt}zder}\ {\isacharparenleft}{\kern0pt}{\isasymlambda}{\isacharunderscore}{\kern0pt}{\isachardot}{\kern0pt}\ \isaconst{True}{\isacharparenright}{\kern0pt}\ {\isacharparenleft}{\kern0pt}{\isasymlambda}\isabound{c}{\isachardot}{\kern0pt}\ \isaconst{zf{\isacharunderscore}{\kern0pt}syntax{\isachardot}{\kern0pt}zf{\isacharunderscore}{\kern0pt}axiom}\ {\isasymlbrace}\isaconst{roNot}{\isasymrbrace}\ {\isasymlbrace}\isaconst{roOr}{\isasymrbrace}\ {\isasymlbrace}\isaconst{roEq}{\isasymrbrace}\ {\isadigit{1}}{\isadigit{0}}\ {\isadigit{1}}{\isadigit{1}}\ \isavar{wac}\ \isabound{c}\ {\isasymor}\ \isaconst{tuAx}\ \isabound{c}{\isacharparenright}{\kern0pt}{\isacharparenright}{\kern0pt}\ \isavar{P}\ {\isacharbraceleft}{\kern0pt}{\isacharbar}{\kern0pt}{\isacharbar}{\kern0pt}{\isacharbraceright}{\kern0pt}\ {\isacharparenleft}{\kern0pt}\isactrlbold {\isasymnot}\isactrlbold v\isactrlsub {\isadigit{0}}\ \isactrlbold {\isacharequal}{\kern0pt}\ \isactrlbold v\isactrlsub {\isadigit{0}}{\isacharparenright}{\kern0pt}{\isacharsemicolon}{\kern0pt}\ \isaconst{zf{\isacharunderscore}{\kern0pt}syntax{\isachardot}{\kern0pt}zz{\isacharunderscore}{\kern0pt}xwf{\isacharunderscore}{\kern0pt}prf}\ {\isasymlbrace}\isaconst{roNot}{\isasymrbrace}\ {\isasymlbrace}\isaconst{roOr}{\isasymrbrace}\ {\isasymlbrace}\isaconst{roEq}{\isasymrbrace}\ {\isadigit{1}}{\isadigit{0}}\ {\isadigit{1}}{\isadigit{1}}\ {\isacharbraceleft}{\kern0pt}{\isadigit{2}}{\isadigit{5}}{\isacharbraceright}{\kern0pt}\ {\isacharparenleft}{\kern0pt}{\isasymlambda}{\isacharunderscore}{\kern0pt}{\isachardot}{\kern0pt}\ {\isadigit{1}}{\isacharparenright}{\kern0pt}\ \isavar{P}{\isasymrbrakk}\ {\isasymLongrightarrow}\ {\isasymexists}\isabound{Q}{\isachardot}{\kern0pt}\ \isaconst{prf{\isacharunderscore}{\kern0pt}derives{\isachardot}{\kern0pt}proves}\ {\isacharparenleft}{\kern0pt}\isaconst{gzf{\isacharunderscore}{\kern0pt}derives}\ \isavar{gp}{\isacharparenright}{\kern0pt}\ \isabound{Q}\ {\isacharbraceleft}{\kern0pt}{\isacharbar}{\kern0pt}{\isacharbar}{\kern0pt}{\isacharbraceright}{\kern0pt}\ {\isacharparenleft}{\kern0pt}\isactrlbold {\isadigit{0}}\ \isactrlbold {\isacharequal}{\kern0pt}\ \isactrlbold {\isadigit{1}}{\isacharparenright}{\kern0pt}}%
}%
\SNIP{Hybrids-Paper-Statements:thm:wfc-finsertI-0}{%
\isakeywordONE{thm}\isamarkupfalse%
\ wfc{\isacharunderscore}{\kern0pt}finsertI%
\isanewline%
}%
\SNIP{Hybrids-Paper-Statements:thm:wfc-finsertI-1}{%
\isa{{\isasymlbrakk}\isaconst{wft}\ \isavar{a}{\isacharsemicolon}{\kern0pt}\ \isaconst{wfc}\ \isavar{{\isasymGamma}}{\isasymrbrakk}\ {\isasymLongrightarrow}\ \isaconst{wfc}\ {\isacharparenleft}{\kern0pt}\isavar{a}\ {\isasymtriangleright}\ \isavar{{\isasymGamma}}{\isacharparenright}{\kern0pt}}%
}%
\SNIP{Hybrids-Paper-Statements:thm:zsx-gdec-0}{%
\isakeywordONE{thm}\isamarkupfalse%
\ zsx{\isacharunderscore}{\kern0pt}gdec%
\isanewline%
}%
\SNIP{Hybrids-Paper-Statements:thm:zsx-gdec-1}{%
\isa{\isavar{{\isasymGamma}}\ {\isasymturnstile}\ \isavar{c}\ \isactrlbold N\ {\isasymLongrightarrow}\ \isavar{{\isasymGamma}}\ {\isasymturnstile}\ \isaconst{zsx{\isacharunderscore}{\kern0pt}gNeg}\ \isavar{c}\ \isactrlbold B\isasep\isanewline%
}%
\SNIP{Hybrids-Paper-Statements:thm:zsx-gdec-2}{%
\isavar{{\isasymGamma}}\ {\isasymturnstile}\ \isavar{c}\ \isactrlbold N\ {\isasymLongrightarrow}\ \isavar{{\isasymGamma}}\ {\isasymturnstile}\ \isaconst{zsx{\isacharunderscore}{\kern0pt}gOr}\ \isavar{c}\ \isactrlbold B\isasep\isanewline%
}%
\SNIP{Hybrids-Paper-Statements:thm:zsx-gdec-3}{%
\isavar{{\isasymGamma}}\ {\isasymturnstile}\ \isavar{c}\ \isactrlbold N\ {\isasymLongrightarrow}\ \isavar{{\isasymGamma}}\ {\isasymturnstile}\ \isaconst{zsx{\isacharunderscore}{\kern0pt}gAll}\ \isavar{c}\ \isactrlbold B\isasep\isanewline%
}%
\SNIP{Hybrids-Paper-Statements:thm:zsx-gdec-4}{%
\isavar{{\isasymGamma}}\ {\isasymturnstile}\ \isavar{c}\ \isactrlbold N\ {\isasymLongrightarrow}\ \isavar{{\isasymGamma}}\ {\isasymturnstile}\ \isaconst{zsx{\isacharunderscore}{\kern0pt}gAt}\ \isavar{c}\ \isactrlbold B}%
}%
\SNIP{Hybrids-Paper-Statements:thm:zsx-lt-Neg-0}{%
\isakeywordONE{thm}\isamarkupfalse%
\ zsx{\isacharunderscore}{\kern0pt}lt{\isacharunderscore}{\kern0pt}Neg%
\isanewline%
}%
\SNIP{Hybrids-Paper-Statements:thm:zsx-lt-Neg-1}{%
\isa{{\isasymlbrakk}\isavar{{\isasymGamma}}\ {\isasymturnstile}\ \isavar{c}\ \isactrlbold N{\isacharsemicolon}{\kern0pt}\ \isavar{{\isasymGamma}}\ {\isasymturnstile}\ \isaconst{zsx{\isacharunderscore}{\kern0pt}gNeg}\ \isavar{c}{\isasymrbrakk}\ {\isasymLongrightarrow}\ \isavar{{\isasymGamma}}\ {\isasymturnstile}\ \isaconst{gapSub}\ {\isacharparenleft}{\kern0pt}\isactrlbold S\ \isaconst{zsx{\isacharunderscore}{\kern0pt}k{\isadigit{1}}}\ \isavar{c}{\isacharparenright}{\kern0pt}\ \isavar{c}\ \isactrlbold {\isacharequal}{\kern0pt}\ \isactrlbold {\isadigit{0}}}%
}%
\SNIP{Hybrids-Paper-Statements:thm:zsx-lt-Or1-0}{%
\isakeywordONE{thm}\isamarkupfalse%
\ zsx{\isacharunderscore}{\kern0pt}lt{\isacharunderscore}{\kern0pt}Or{\isadigit{1}}%
\isanewline%
}%
\SNIP{Hybrids-Paper-Statements:thm:zsx-lt-Or1-1}{%
\isa{{\isasymlbrakk}\isavar{{\isasymGamma}}\ {\isasymturnstile}\ \isavar{c}\ \isactrlbold N{\isacharsemicolon}{\kern0pt}\ \isavar{{\isasymGamma}}\ {\isasymturnstile}\ \isaconst{zsx{\isacharunderscore}{\kern0pt}gOr}\ \isavar{c}{\isasymrbrakk}\ {\isasymLongrightarrow}\ \isavar{{\isasymGamma}}\ {\isasymturnstile}\ \isaconst{gapSub}\ {\isacharparenleft}{\kern0pt}\isactrlbold S\ \isaconst{zsx{\isacharunderscore}{\kern0pt}k{\isadigit{1}}}\ \isavar{c}{\isacharparenright}{\kern0pt}\ \isavar{c}\ \isactrlbold {\isacharequal}{\kern0pt}\ \isactrlbold {\isadigit{0}}}%
}%
\SNIP{Hybrids-Paper-Statements:thm:zsx-lt-Or2-0}{%
\isakeywordONE{thm}\isamarkupfalse%
\ zsx{\isacharunderscore}{\kern0pt}lt{\isacharunderscore}{\kern0pt}Or{\isadigit{2}}%
\isanewline%
}%
\SNIP{Hybrids-Paper-Statements:thm:zsx-lt-Or2-1}{%
\isa{{\isasymlbrakk}\isavar{{\isasymGamma}}\ {\isasymturnstile}\ \isavar{c}\ \isactrlbold N{\isacharsemicolon}{\kern0pt}\ \isavar{{\isasymGamma}}\ {\isasymturnstile}\ \isaconst{zsx{\isacharunderscore}{\kern0pt}gOr}\ \isavar{c}{\isasymrbrakk}\ {\isasymLongrightarrow}\ \isavar{{\isasymGamma}}\ {\isasymturnstile}\ \isaconst{gapSub}\ {\isacharparenleft}{\kern0pt}\isactrlbold S\ \isaconst{zsx{\isacharunderscore}{\kern0pt}k{\isadigit{2}}}\ \isavar{c}{\isacharparenright}{\kern0pt}\ \isavar{c}\ \isactrlbold {\isacharequal}{\kern0pt}\ \isactrlbold {\isadigit{0}}}%
}%
\SNIP{Hybrids-Paper-Statements:thm:zsx-num-All-0}{%
\isakeywordONE{thm}\isamarkupfalse%
\ zsx{\isacharunderscore}{\kern0pt}num{\isacharunderscore}{\kern0pt}All%
\isanewline%
}%
\SNIP{Hybrids-Paper-Statements:thm:zsx-num-All-1}{%
\isa{\isavar{{\isasymGamma}}\ {\isasymturnstile}\ \isactrlbold n{\isasymlbrace}\isaconst{trm{\isacharunderscore}{\kern0pt}all{\isacharunderscore}{\kern0pt}prim{\isachardot}{\kern0pt}trmAll}\ {\isadigit{1}}{\isadigit{1}}\ \isavar{a}{\isasymrbrace}\ \isactrlbold {\isacharequal}{\kern0pt}\ \isaconst{zsx{\isacharunderscore}{\kern0pt}mkAll}\ {\isacharparenleft}{\kern0pt}\isactrlbold n{\isasymlbrace}\isavar{a}{\isasymrbrace}{\isacharparenright}{\kern0pt}}%
}%
\SNIP{Hybrids-Paper-Statements:thm:zsx-num-In-0}{%
\isakeywordONE{thm}\isamarkupfalse%
\ zsx{\isacharunderscore}{\kern0pt}num{\isacharunderscore}{\kern0pt}In%
\isanewline%
}%
\SNIP{Hybrids-Paper-Statements:thm:zsx-num-In-1}{%
\isa{\isavar{{\isasymGamma}}\ {\isasymturnstile}\ \isactrlbold n{\isasymlbrace}\isaconst{trm{\isacharunderscore}{\kern0pt}rel{\isadigit{2}}{\isacharunderscore}{\kern0pt}prim{\isachardot}{\kern0pt}trmRel}\ {\isadigit{1}}{\isadigit{0}}\ {\isacharparenleft}{\kern0pt}\isaconst{trmVar}\ \isavar{p}{\isacharparenright}{\kern0pt}\ {\isacharparenleft}{\kern0pt}\isaconst{trmVar}\ \isavar{q}{\isacharparenright}{\kern0pt}{\isasymrbrace}\ \isactrlbold {\isacharequal}{\kern0pt}\ \isaconst{zsx{\isacharunderscore}{\kern0pt}mkIn}\ {\isacharparenleft}{\kern0pt}\isaconst{zsx{\isacharunderscore}{\kern0pt}vc}\ {\isacharparenleft}{\kern0pt}\isactrlbold n\isavar{p}{\isacharparenright}{\kern0pt}{\isacharparenright}{\kern0pt}\ {\isacharparenleft}{\kern0pt}\isaconst{zsx{\isacharunderscore}{\kern0pt}vc}\ {\isacharparenleft}{\kern0pt}\isactrlbold n\isavar{q}{\isacharparenright}{\kern0pt}{\isacharparenright}{\kern0pt}}%
}%
\SNIP{Hybrids-Paper-Statements:thm:zsx-num-Neg-0}{%
\isakeywordONE{thm}\isamarkupfalse%
\ zsx{\isacharunderscore}{\kern0pt}num{\isacharunderscore}{\kern0pt}Neg%
\isanewline%
}%
\SNIP{Hybrids-Paper-Statements:thm:zsx-num-Neg-1}{%
\isa{\isavar{{\isasymGamma}}\ {\isasymturnstile}\ \isactrlbold n{\isasymlbrace}\isactrlbold {\isasymnot}\isavar{a}{\isasymrbrace}\ \isactrlbold {\isacharequal}{\kern0pt}\ \isaconst{mkNegS}\ {\isacharparenleft}{\kern0pt}\isactrlbold n{\isasymlbrace}\isavar{a}{\isasymrbrace}{\isacharparenright}{\kern0pt}}%
}%
\SNIP{Hybrids-Paper-Statements:thm:ir-allE-0}{%
\isakeywordONE{thm}\isamarkupfalse%
\ ir{\isacharunderscore}{\kern0pt}allE%
\isanewline%
}%
\SNIP{Hybrids-Paper-Statements:thm:ir-allE-1}{%
\isa{{\isasymlbrakk}\isavar{{\isasymGamma}}\ {\isasymturnstile}\ \isactrlbold A\ \isactrlbold {\isasymcdot}\ \isavar{f}{\isacharsemicolon}{\kern0pt}\ \isavar{{\isasymGamma}}\ {\isasymturnstile}\ \isavar{a}\ \isactrlbold N{\isasymrbrakk}\ {\isasymLongrightarrow}\ \isavar{{\isasymGamma}}\ {\isasymturnstile}\ \isavar{f}\ \isactrlbold {\isasymcdot}\ \isavar{a}}%
}%
\SNIP{Hybrids-Paper-Statements:thm:ir-allI-0}{%
\isakeywordONE{thm}\isamarkupfalse%
\ ir{\isacharunderscore}{\kern0pt}allI%
\isanewline%
}%
\SNIP{Hybrids-Paper-Statements:thm:ir-allI-1}{%
\isa{\isactrlbold v\isactrlsub {\isadigit{0}}\ \isactrlbold N\ {\isasymtriangleright}\ {\isasymupharpoonleft}\isavar{{\isasymGamma}}\ {\isasymturnstile}\ {\isacharparenleft}{\kern0pt}{\isasymupharpoonleft}\isavar{f}{\isacharparenright}{\kern0pt}\ \isactrlbold {\isasymcdot}\ \isactrlbold v\isactrlsub {\isadigit{0}}\ {\isasymLongrightarrow}\ \isavar{{\isasymGamma}}\ {\isasymturnstile}\ \isactrlbold A\ \isactrlbold {\isasymcdot}\ \isavar{f}}%
}%
\SNIP{Hybrids-Paper-Statements:thm:ir-allI-open-0}{%
\isakeywordONE{thm}\isamarkupfalse%
\ ir{\isacharunderscore}{\kern0pt}allI{\isacharunderscore}{\kern0pt}open%
\isanewline%
}%
\SNIP{Hybrids-Paper-Statements:thm:ir-allI-open-1}{%
\isa{\isactrlbold v\isactrlsub {\isadigit{0}}\ \isactrlbold N\ {\isasymtriangleright}\ {\isasymupharpoonleft}\isavar{{\isasymGamma}}\ {\isasymturnstile}\ \isavar{c}\ {\isasymLongrightarrow}\ \isavar{{\isasymGamma}}\ {\isasymturnstile}\ \isactrlbold A\ \isactrlbold {\isasymcdot}\ {\isacharparenleft}{\kern0pt}\isactrlbold {\isasymlambda}\isavar{c}{\isacharparenright}{\kern0pt}}%
}%
\SNIP{Hybrids-Paper-Statements:thm:ir-boolI-0}{%
\isakeywordONE{thm}\isamarkupfalse%
\ ir{\isacharunderscore}{\kern0pt}boolI%
\isanewline%
}%
\SNIP{Hybrids-Paper-Statements:thm:ir-boolI-1}{%
\isa{\isavar{{\isasymGamma}}\ {\isasymturnstile}\ \isavar{a}\ \isactrlbold {\isasymor}\ \isactrlbold {\isasymnot}\isavar{a}\ {\isasymLongrightarrow}\ \isavar{{\isasymGamma}}\ {\isasymturnstile}\ \isavar{a}\ \isactrlbold B}%
}%
\SNIP{Hybrids-Paper-Statements:thm:ir-conv-0}{%
\isakeywordONE{thm}\isamarkupfalse%
\ ir{\isacharunderscore}{\kern0pt}conv%
\isanewline%
}%
\SNIP{Hybrids-Paper-Statements:thm:ir-conv-1}{%
\isa{{\isasymlbrakk}\isavar{{\isasymGamma}}\ {\isasymturnstile}\ \isavar{c{\isacharprime}{\kern0pt}}{\isacharsemicolon}{\kern0pt}\ \isaconst{hstep}\ \isavar{c}\ \isavar{c{\isacharprime}{\kern0pt}}{\isasymrbrakk}\ {\isasymLongrightarrow}\ \isavar{{\isasymGamma}}\ {\isasymturnstile}\ \isavar{c}}%
}%
\SNIP{Hybrids-Paper-Statements:thm:ir-convE-0}{%
\isakeywordONE{thm}\isamarkupfalse%
\ ir{\isacharunderscore}{\kern0pt}convE%
\isanewline%
}%
\SNIP{Hybrids-Paper-Statements:thm:ir-convE-1}{%
\isa{{\isasymlbrakk}\isavar{{\isasymGamma}}\ {\isasymturnstile}\ \isavar{c}{\isacharsemicolon}{\kern0pt}\ \isaconst{hstep}\ \isavar{c}\ \isavar{c{\isacharprime}{\kern0pt}}{\isasymrbrakk}\ {\isasymLongrightarrow}\ \isavar{{\isasymGamma}}\ {\isasymturnstile}\ \isavar{c{\isacharprime}{\kern0pt}}}%
}%
\SNIP{Hybrids-Paper-Statements:thm:ir-conv-neg-0}{%
\isakeywordONE{thm}\isamarkupfalse%
\ ir{\isacharunderscore}{\kern0pt}conv{\isacharunderscore}{\kern0pt}neg%
\isanewline%
}%
\SNIP{Hybrids-Paper-Statements:thm:ir-conv-neg-1}{%
\isa{{\isasymlbrakk}\isavar{{\isasymGamma}}\ {\isasymturnstile}\ \isactrlbold {\isasymnot}\isavar{c{\isacharprime}{\kern0pt}}{\isacharsemicolon}{\kern0pt}\ \isaconst{hstep}\ \isavar{c}\ \isavar{c{\isacharprime}{\kern0pt}}{\isasymrbrakk}\ {\isasymLongrightarrow}\ \isavar{{\isasymGamma}}\ {\isasymturnstile}\ \isactrlbold {\isasymnot}\isavar{c}}%
}%
\SNIP{Hybrids-Paper-Statements:thm:ir-conv-negE-0}{%
\isakeywordONE{thm}\isamarkupfalse%
\ ir{\isacharunderscore}{\kern0pt}conv{\isacharunderscore}{\kern0pt}negE%
\isanewline%
}%
\SNIP{Hybrids-Paper-Statements:thm:ir-conv-negE-1}{%
\isa{{\isasymlbrakk}\isavar{{\isasymGamma}}\ {\isasymturnstile}\ \isactrlbold {\isasymnot}\isavar{c}{\isacharsemicolon}{\kern0pt}\ \isaconst{hstep}\ \isavar{c}\ \isavar{c{\isacharprime}{\kern0pt}}{\isasymrbrakk}\ {\isasymLongrightarrow}\ \isavar{{\isasymGamma}}\ {\isasymturnstile}\ \isactrlbold {\isasymnot}\isavar{c{\isacharprime}{\kern0pt}}}%
}%
\SNIP{Hybrids-Paper-Statements:thm:ir-cut-0}{%
\isakeywordONE{thm}\isamarkupfalse%
\ ir{\isacharunderscore}{\kern0pt}cut%
\isanewline%
}%
\SNIP{Hybrids-Paper-Statements:thm:ir-cut-1}{%
\isa{{\isasymlbrakk}\isavar{{\isasymGamma}}\ {\isasymturnstile}\ \isavar{a}{\isacharsemicolon}{\kern0pt}\ \isavar{a}\ {\isasymtriangleright}\ \isavar{{\isasymGamma}}\ {\isasymturnstile}\ \isavar{c}{\isasymrbrakk}\ {\isasymLongrightarrow}\ \isavar{{\isasymGamma}}\ {\isasymturnstile}\ \isavar{c}}%
}%
\SNIP{Hybrids-Paper-Statements:thm:ir-disjE1-0}{%
\isakeywordONE{thm}\isamarkupfalse%
\ ir{\isacharunderscore}{\kern0pt}disjE{\isadigit{1}}%
\isanewline%
}%
\SNIP{Hybrids-Paper-Statements:thm:ir-disjE1-1}{%
\isa{{\isasymlbrakk}\isavar{{\isasymGamma}}\ {\isasymturnstile}\ \isavar{a}\ \isactrlbold {\isasymor}\ \isavar{b}{\isacharsemicolon}{\kern0pt}\ \isavar{a}\ {\isasymtriangleright}\ \isavar{{\isasymGamma}}\ {\isasymturnstile}\ \isavar{c}{\isacharsemicolon}{\kern0pt}\ \isavar{b}\ {\isasymtriangleright}\ \isavar{{\isasymGamma}}\ {\isasymturnstile}\ \isavar{c}{\isasymrbrakk}\ {\isasymLongrightarrow}\ \isavar{{\isasymGamma}}\ {\isasymturnstile}\ \isavar{c}}%
}%
\SNIP{Hybrids-Paper-Statements:thm:ir-disjE2-0}{%
\isakeywordONE{thm}\isamarkupfalse%
\ ir{\isacharunderscore}{\kern0pt}disjE{\isadigit{2}}%
\isanewline%
}%
\SNIP{Hybrids-Paper-Statements:thm:ir-disjE2-1}{%
\isa{\isavar{{\isasymGamma}}\ {\isasymturnstile}\ \isactrlbold {\isasymnot}{\isacharparenleft}{\kern0pt}\isavar{a}\ \isactrlbold {\isasymor}\ \isavar{b}{\isacharparenright}{\kern0pt}\ {\isasymLongrightarrow}\ \isavar{{\isasymGamma}}\ {\isasymturnstile}\ \isactrlbold {\isasymnot}\isavar{a}}%
}%
\SNIP{Hybrids-Paper-Statements:thm:ir-disjE3-0}{%
\isakeywordONE{thm}\isamarkupfalse%
\ ir{\isacharunderscore}{\kern0pt}disjE{\isadigit{3}}%
\isanewline%
}%
\SNIP{Hybrids-Paper-Statements:thm:ir-disjE3-1}{%
\isa{\isavar{{\isasymGamma}}\ {\isasymturnstile}\ \isactrlbold {\isasymnot}{\isacharparenleft}{\kern0pt}\isavar{a}\ \isactrlbold {\isasymor}\ \isavar{b}{\isacharparenright}{\kern0pt}\ {\isasymLongrightarrow}\ \isavar{{\isasymGamma}}\ {\isasymturnstile}\ \isactrlbold {\isasymnot}\isavar{b}}%
}%
\SNIP{Hybrids-Paper-Statements:thm:ir-disjI1-0}{%
\isakeywordONE{thm}\isamarkupfalse%
\ ir{\isacharunderscore}{\kern0pt}disjI{\isadigit{1}}%
\isanewline%
}%
\SNIP{Hybrids-Paper-Statements:thm:ir-disjI1-1}{%
\isa{{\isasymlbrakk}\isavar{{\isasymGamma}}\ {\isasymturnstile}\ \isavar{a}{\isacharsemicolon}{\kern0pt}\ \isaconst{wft}\ \isavar{b}{\isasymrbrakk}\ {\isasymLongrightarrow}\ \isavar{{\isasymGamma}}\ {\isasymturnstile}\ \isavar{a}\ \isactrlbold {\isasymor}\ \isavar{b}}%
}%
\SNIP{Hybrids-Paper-Statements:thm:ir-disjI2-0}{%
\isakeywordONE{thm}\isamarkupfalse%
\ ir{\isacharunderscore}{\kern0pt}disjI{\isadigit{2}}%
\isanewline%
}%
\SNIP{Hybrids-Paper-Statements:thm:ir-disjI2-1}{%
\isa{{\isasymlbrakk}\isavar{{\isasymGamma}}\ {\isasymturnstile}\ \isavar{b}{\isacharsemicolon}{\kern0pt}\ \isaconst{wft}\ \isavar{a}{\isasymrbrakk}\ {\isasymLongrightarrow}\ \isavar{{\isasymGamma}}\ {\isasymturnstile}\ \isavar{a}\ \isactrlbold {\isasymor}\ \isavar{b}}%
}%
\SNIP{Hybrids-Paper-Statements:thm:ir-disjI3-0}{%
\isakeywordONE{thm}\isamarkupfalse%
\ ir{\isacharunderscore}{\kern0pt}disjI{\isadigit{3}}%
\isanewline%
}%
\SNIP{Hybrids-Paper-Statements:thm:ir-disjI3-1}{%
\isa{{\isasymlbrakk}\isavar{{\isasymGamma}}\ {\isasymturnstile}\ \isactrlbold {\isasymnot}\isavar{a}{\isacharsemicolon}{\kern0pt}\ \isavar{{\isasymGamma}}\ {\isasymturnstile}\ \isactrlbold {\isasymnot}\isavar{b}{\isasymrbrakk}\ {\isasymLongrightarrow}\ \isavar{{\isasymGamma}}\ {\isasymturnstile}\ \isactrlbold {\isasymnot}{\isacharparenleft}{\kern0pt}\isavar{a}\ \isactrlbold {\isasymor}\ \isavar{b}{\isacharparenright}{\kern0pt}}%
}%
\SNIP{Hybrids-Paper-Statements:thm:ir-dnegE-0}{%
\isakeywordONE{thm}\isamarkupfalse%
\ ir{\isacharunderscore}{\kern0pt}dnegE%
\isanewline%
}%
\SNIP{Hybrids-Paper-Statements:thm:ir-dnegE-1}{%
\isa{\isavar{{\isasymGamma}}\ {\isasymturnstile}\ \isactrlbold {\isasymnot}\isactrlbold {\isasymnot}\isavar{a}\ {\isasymLongrightarrow}\ \isavar{{\isasymGamma}}\ {\isasymturnstile}\ \isavar{a}}%
}%
\SNIP{Hybrids-Paper-Statements:thm:ir-dnegI-0}{%
\isakeywordONE{thm}\isamarkupfalse%
\ ir{\isacharunderscore}{\kern0pt}dnegI%
\isanewline%
}%
\SNIP{Hybrids-Paper-Statements:thm:ir-dnegI-1}{%
\isa{\isavar{{\isasymGamma}}\ {\isasymturnstile}\ \isavar{a}\ {\isasymLongrightarrow}\ \isavar{{\isasymGamma}}\ {\isasymturnstile}\ \isactrlbold {\isasymnot}\isactrlbold {\isasymnot}\isavar{a}}%
}%
\SNIP{Hybrids-Paper-Statements:thm:ir-eqTI-0}{%
\isakeywordONE{thm}\isamarkupfalse%
\ ir{\isacharunderscore}{\kern0pt}eqTI%
\isanewline%
}%
\SNIP{Hybrids-Paper-Statements:thm:ir-eqTI-1}{%
\isa{{\isasymlbrakk}\isavar{{\isasymGamma}}\ {\isasymturnstile}\ \isavar{a}\ \isactrlbold N{\isacharsemicolon}{\kern0pt}\ \isavar{{\isasymGamma}}\ {\isasymturnstile}\ \isavar{b}\ \isactrlbold N{\isasymrbrakk}\ {\isasymLongrightarrow}\ \isavar{{\isasymGamma}}\ {\isasymturnstile}\ \isavar{a}\ \isactrlbold {\isacharequal}{\kern0pt}\ \isavar{b}\ \isactrlbold B}%
}%
\SNIP{Hybrids-Paper-Statements:thm:ir-hyp-0}{%
\isakeywordONE{thm}\isamarkupfalse%
\ ir{\isacharunderscore}{\kern0pt}hyp%
\isanewline%
}%
\SNIP{Hybrids-Paper-Statements:thm:ir-hyp-1}{%
\isa{\isaconst{wft}\ \isavar{c}\ {\isasymLongrightarrow}\ \isavar{c}\ {\isasymtriangleright}\ \isavar{{\isasymGamma}}\ {\isasymturnstile}\ \isavar{c}}%
}%
\SNIP{Hybrids-Paper-Statements:thm:ir-impI-bool-0}{%
\isakeywordONE{thm}\isamarkupfalse%
\ ir{\isacharunderscore}{\kern0pt}impI{\isacharunderscore}{\kern0pt}bool%
\isanewline%
}%
\SNIP{Hybrids-Paper-Statements:thm:ir-impI-bool-1}{%
\isa{{\isasymlbrakk}\isavar{{\isasymGamma}}\ {\isasymturnstile}\ \isavar{a}\ \isactrlbold B{\isacharsemicolon}{\kern0pt}\ \isavar{a}\ {\isasymtriangleright}\ \isavar{{\isasymGamma}}\ {\isasymturnstile}\ \isavar{c}{\isasymrbrakk}\ {\isasymLongrightarrow}\ \isavar{{\isasymGamma}}\ {\isasymturnstile}\ \isavar{a}\ \isactrlbold {\isasymlongrightarrow}\ \isavar{c}}%
}%
\SNIP{Hybrids-Paper-Statements:thm:ir-impTI-0}{%
\isakeywordONE{thm}\isamarkupfalse%
\ ir{\isacharunderscore}{\kern0pt}impTI%
\isanewline%
}%
\SNIP{Hybrids-Paper-Statements:thm:ir-impTI-1}{%
\isa{{\isasymlbrakk}\isavar{{\isasymGamma}}\ {\isasymturnstile}\ \isavar{a}\ \isactrlbold B{\isacharsemicolon}{\kern0pt}\ \isavar{{\isasymGamma}}\ {\isasymturnstile}\ \isavar{b}\ \isactrlbold B{\isasymrbrakk}\ {\isasymLongrightarrow}\ \isavar{{\isasymGamma}}\ {\isasymturnstile}\ \isavar{a}\ \isactrlbold {\isasymlongrightarrow}\ \isavar{b}\ \isactrlbold B}%
}%
\SNIP{Hybrids-Paper-Statements:thm:ir-mp-0}{%
\isakeywordONE{thm}\isamarkupfalse%
\ ir{\isacharunderscore}{\kern0pt}mp%
\isanewline%
}%
\SNIP{Hybrids-Paper-Statements:thm:ir-mp-1}{%
\isa{{\isasymlbrakk}\isavar{{\isasymGamma}}\ {\isasymturnstile}\ \isavar{a}\ \isactrlbold {\isasymlongrightarrow}\ \isavar{c}{\isacharsemicolon}{\kern0pt}\ \isavar{{\isasymGamma}}\ {\isasymturnstile}\ \isavar{a}{\isacharsemicolon}{\kern0pt}\ \isaconst{wft}\ \isavar{c}{\isasymrbrakk}\ {\isasymLongrightarrow}\ \isavar{{\isasymGamma}}\ {\isasymturnstile}\ \isavar{c}}%
}%
\SNIP{Hybrids-Paper-Statements:thm:ir-negE-0}{%
\isakeywordONE{thm}\isamarkupfalse%
\ ir{\isacharunderscore}{\kern0pt}negE%
\isanewline%
}%
\SNIP{Hybrids-Paper-Statements:thm:ir-negE-1}{%
\isa{{\isasymlbrakk}\isavar{{\isasymGamma}}\ {\isasymturnstile}\ \isactrlbold {\isasymnot}\isavar{a}{\isacharsemicolon}{\kern0pt}\ \isavar{{\isasymGamma}}\ {\isasymturnstile}\ \isavar{a}{\isacharsemicolon}{\kern0pt}\ \isaconst{wft}\ \isavar{c}{\isasymrbrakk}\ {\isasymLongrightarrow}\ \isavar{{\isasymGamma}}\ {\isasymturnstile}\ \isavar{c}}%
}%
\SNIP{Hybrids-Paper-Statements:thm:ir-negTI-0}{%
\isakeywordONE{thm}\isamarkupfalse%
\ ir{\isacharunderscore}{\kern0pt}negTI%
\isanewline%
}%
\SNIP{Hybrids-Paper-Statements:thm:ir-negTI-1}{%
\isa{\isavar{{\isasymGamma}}\ {\isasymturnstile}\ \isavar{a}\ \isactrlbold B\ {\isasymLongrightarrow}\ \isavar{{\isasymGamma}}\ {\isasymturnstile}\ \isactrlbold {\isasymnot}\isavar{a}\ \isactrlbold B}%
}%
\SNIP{Hybrids-Paper-Statements:thm:ir-not-allE-0}{%
\isakeywordONE{thm}\isamarkupfalse%
\ ir{\isacharunderscore}{\kern0pt}not{\isacharunderscore}{\kern0pt}allE%
\isanewline%
}%
\SNIP{Hybrids-Paper-Statements:thm:ir-not-allE-1}{%
\isa{{\isasymlbrakk}\isavar{{\isasymGamma}}\ {\isasymturnstile}\ \isactrlbold {\isasymnot}\isactrlbold A\ \isactrlbold {\isasymcdot}\ \isavar{f}{\isacharsemicolon}{\kern0pt}\ \isactrlbold v\isactrlsub {\isadigit{0}}\ \isactrlbold N\ {\isasymtriangleright}\ \isactrlbold {\isasymnot}{\isacharparenleft}{\kern0pt}{\isasymupharpoonleft}\isavar{f}{\isacharparenright}{\kern0pt}\ \isactrlbold {\isasymcdot}\ \isactrlbold v\isactrlsub {\isadigit{0}}\ {\isasymtriangleright}\ {\isasymupharpoonleft}\isavar{{\isasymGamma}}\ {\isasymturnstile}\ {\isasymupharpoonleft}\isavar{c}{\isasymrbrakk}\ {\isasymLongrightarrow}\ \isavar{{\isasymGamma}}\ {\isasymturnstile}\ \isavar{c}}%
}%
\SNIP{Hybrids-Paper-Statements:thm:ir-not-allI-0}{%
\isakeywordONE{thm}\isamarkupfalse%
\ ir{\isacharunderscore}{\kern0pt}not{\isacharunderscore}{\kern0pt}allI%
\isanewline%
}%
\SNIP{Hybrids-Paper-Statements:thm:ir-not-allI-1}{%
\isa{{\isasymlbrakk}\isavar{{\isasymGamma}}\ {\isasymturnstile}\ \isactrlbold {\isasymnot}\isavar{f}\ \isactrlbold {\isasymcdot}\ \isavar{a}{\isacharsemicolon}{\kern0pt}\ \isavar{{\isasymGamma}}\ {\isasymturnstile}\ \isavar{a}\ \isactrlbold N{\isasymrbrakk}\ {\isasymLongrightarrow}\ \isavar{{\isasymGamma}}\ {\isasymturnstile}\ \isactrlbold {\isasymnot}\isactrlbold A\ \isactrlbold {\isasymcdot}\ \isavar{f}}%
}%
\SNIP{Hybrids-Paper-Statements:thm:ir-orTI-0}{%
\isakeywordONE{thm}\isamarkupfalse%
\ ir{\isacharunderscore}{\kern0pt}orTI%
\isanewline%
}%
\SNIP{Hybrids-Paper-Statements:thm:ir-orTI-1}{%
\isa{{\isasymlbrakk}\isavar{{\isasymGamma}}\ {\isasymturnstile}\ \isavar{a}\ \isactrlbold B{\isacharsemicolon}{\kern0pt}\ \isavar{{\isasymGamma}}\ {\isasymturnstile}\ \isavar{b}\ \isactrlbold B{\isasymrbrakk}\ {\isasymLongrightarrow}\ \isavar{{\isasymGamma}}\ {\isasymturnstile}\ \isavar{a}\ \isactrlbold {\isasymor}\ \isavar{b}\ \isactrlbold B}%
}%
\SNIP{Hybrids-Paper-Statements:thm:ir-sub1-0}{%
\isakeywordONE{thm}\isamarkupfalse%
\ ir{\isacharunderscore}{\kern0pt}sub{\isadigit{1}}%
\isanewline%
}%
\SNIP{Hybrids-Paper-Statements:thm:ir-sub1-1}{%
\isa{{\isasymlbrakk}\isavar{{\isasymGamma}}\ {\isasymturnstile}\ \isavar{c}{\isacharsemicolon}{\kern0pt}\ \isaconst{wfc}\ \isavar{{\isasymGamma}}{\isacharsemicolon}{\kern0pt}\ \isaconst{wft}\ \isavar{s}{\isasymrbrakk}\ {\isasymLongrightarrow}\ {\isacharbrackleft}{\kern0pt}\isavar{v}{\isasymZpinj}\isavar{s}{\isacharbrackright}{\kern0pt}\isavar{{\isasymGamma}}\ {\isasymturnstile}\ {\isacharbrackleft}{\kern0pt}\isavar{v}{\isasymZpinj}\isavar{s}{\isacharbrackright}{\kern0pt}\isavar{c}}%
}%
\SNIP{Hybrids-Paper-Statements:thm:ir-subf-0}{%
\isakeywordONE{thm}\isamarkupfalse%
\ ir{\isacharunderscore}{\kern0pt}subf%
\isanewline%
}%
\SNIP{Hybrids-Paper-Statements:thm:ir-subf-1}{%
\isa{{\isasymlbrakk}\isavar{{\isasymGamma}}\ {\isasymturnstile}\ \isavar{c}{\isacharsemicolon}{\kern0pt}\ \isaconst{wfc}\ \isavar{{\isasymGamma}}{\isacharsemicolon}{\kern0pt}\ {\isasymAnd}\isabound{v}{\isachardot}{\kern0pt}\ \isaconst{wft}\ {\isacharparenleft}{\kern0pt}\isavar{{\isasymsigma}}\ \isabound{v}{\isacharparenright}{\kern0pt}{\isasymrbrakk}\ {\isasymLongrightarrow}\ {\isacharparenleft}{\kern0pt}{\isasymdownharpoonleft}{\isacharparenright}{\kern0pt}\ \isavar{{\isasymsigma}}\ {\isacharbar}{\kern0pt}{\isacharbackquote}{\kern0pt}{\isacharbar}{\kern0pt}\ \isavar{{\isasymGamma}}\ {\isasymturnstile}\ \isavar{{\isasymsigma}}\ {\isasymdownharpoonleft}\ \isavar{c}}%
}%
\SNIP{Hybrids-Paper-Statements:thm:ir-suc-ne0-0}{%
\isakeywordONE{thm}\isamarkupfalse%
\ ir{\isacharunderscore}{\kern0pt}suc{\isacharunderscore}{\kern0pt}ne{\isadigit{0}}%
\isanewline%
}%
\SNIP{Hybrids-Paper-Statements:thm:ir-suc-ne0-1}{%
\isa{\isavar{{\isasymGamma}}\ {\isasymturnstile}\ \isavar{a}\ \isactrlbold N\ {\isasymLongrightarrow}\ \isavar{{\isasymGamma}}\ {\isasymturnstile}\ \isactrlbold S\ \isavar{a}\ \isactrlbold {\isasymnoteq}\ \isactrlbold {\isadigit{0}}}%
}%
\SNIP{Hybrids-Paper-Statements:thm:ir-univE-0}{%
\isakeywordONE{thm}\isamarkupfalse%
\ ir{\isacharunderscore}{\kern0pt}univE%
\isanewline%
}%
\SNIP{Hybrids-Paper-Statements:thm:ir-univE-1}{%
\isa{{\isasymlbrakk}\isavar{{\isasymGamma}}\ {\isasymturnstile}\ \isactrlbold A\ \isactrlbold {\isasymcdot}\ {\isacharparenleft}{\kern0pt}\isactrlbold {\isasymlambda}\isavar{b}{\isacharparenright}{\kern0pt}{\isacharsemicolon}{\kern0pt}\ \isavar{{\isasymGamma}}\ {\isasymturnstile}\ \isavar{j}\ \isactrlbold N{\isasymrbrakk}\ {\isasymLongrightarrow}\ \isavar{{\isasymGamma}}\ {\isasymturnstile}\ \isaconst{bsub}\ \isavar{j}\ \isavar{b}}%
}%
\SNIP{Hybrids-Paper-Statements:thm:ir-weaken0-0}{%
\isakeywordONE{thm}\isamarkupfalse%
\ ir{\isacharunderscore}{\kern0pt}weaken{\isadigit{0}}%
\isanewline%
}%
\SNIP{Hybrids-Paper-Statements:thm:ir-weaken0-1}{%
\isa{{\isasymemptyset}\ {\isasymturnstile}\ \isavar{c}\ {\isasymLongrightarrow}\ \isavar{{\isasymGamma}}\ {\isasymturnstile}\ \isavar{c}}%
}%
\SNIP{Hybrids-Paper-Statements:thm:ir-weaken-sub-0}{%
\isakeywordONE{thm}\isamarkupfalse%
\ ir{\isacharunderscore}{\kern0pt}weaken{\isacharunderscore}{\kern0pt}sub%
\isanewline%
}%
\SNIP{Hybrids-Paper-Statements:thm:ir-weaken-sub-1}{%
\isa{{\isasymlbrakk}\isavar{{\isasymGamma}}\ {\isasymturnstile}\ \isavar{c}{\isacharsemicolon}{\kern0pt}\ \isavar{{\isasymGamma}}\ {\isacharbar}{\kern0pt}{\isasymsubseteq}{\isacharbar}{\kern0pt}\ \isavar{{\isasymDelta}}{\isasymrbrakk}\ {\isasymLongrightarrow}\ \isavar{{\isasymDelta}}\ {\isasymturnstile}\ \isavar{c}}%
}%
\SNIP{Hybrids-Paper-Statements:thm:n2pr-derives-0}{%
\isakeywordONE{thm}\isamarkupfalse%
\ n{\isadigit{2}}pr{\isacharunderscore}{\kern0pt}derives%
\isanewline%
}%
\SNIP{Hybrids-Paper-Statements:thm:n2pr-derives-1}{%
\isa{\isaconst{n{\isadigit{2}}pr}\ {\isacharparenleft}{\kern0pt}{\isasymlambda}\isabound{x}\ \isabound{y}{\isachardot}{\kern0pt}\ {\isasymlbrace}\isaconst{try{\isacharunderscore}{\kern0pt}rule}\ \isaconst{derives}\ \isabound{x}\ \isabound{y}{\isasymrbrace}{\isacharparenright}{\kern0pt}}%
}%
\SNIP{Hybrids-Paper-Statements:thm:rp-allI-0}{%
\isakeywordONE{thm}\isamarkupfalse%
\ rp{\isacharunderscore}{\kern0pt}allI%
\isanewline%
}%
\SNIP{Hybrids-Paper-Statements:thm:rp-allI-1}{%
\isa{{\isasymlbrakk}\isaconst{wfc}\ \isavar{{\isasymDelta}}{\isacharsemicolon}{\kern0pt}\ {\isasymAnd}\isabound{j}{\isachardot}{\kern0pt}\ {\isasymnot}\ \isaconst{free}\ \isabound{j}\ \isavar{{\isasymDelta}}\ {\isasymLongrightarrow}\ \isaconst{trmVar}\ \isabound{j}\ \isactrlbold N\ {\isasymtriangleright}\ \isavar{{\isasymDelta}}\ {\isasymturnstile}\ \isaconst{bsub}\ {\isacharparenleft}{\kern0pt}\isaconst{trmVar}\ \isabound{j}{\isacharparenright}{\kern0pt}\ \isavar{b}{\isasymrbrakk}\ {\isasymLongrightarrow}\ \isavar{{\isasymDelta}}\ {\isasymturnstile}\ \isactrlbold A\ \isactrlbold {\isasymcdot}\ {\isacharparenleft}{\kern0pt}\isactrlbold {\isasymlambda}\isavar{b}{\isacharparenright}{\kern0pt}}%
}%
\SNIP{Hybrids-Paper-Statements:thm:wpI-all-0}{%
\isakeywordONE{thm}\isamarkupfalse%
\ wpI{\isacharunderscore}{\kern0pt}all%
\isanewline%
}%
\SNIP{Hybrids-Paper-Statements:thm:wpI-all-1}{%
\isa{{\isasymlbrakk}\isaconst{wfc}\ \isavar{{\isasymGamma}}{\isacharsemicolon}{\kern0pt}\ {\isasymAnd}\isabound{{\isasymDelta}}\ \isabound{j}{\isachardot}{\kern0pt}\ {\isasymlbrakk}\isaconst{wfc}\ \isabound{{\isasymDelta}}{\isacharsemicolon}{\kern0pt}\ {\isasymAnd}\isabound{{\isasymphi}}{\isachardot}{\kern0pt}\ \isavar{{\isasymGamma}}\ {\isasymturnstile}\ \isabound{{\isasymphi}}\ {\isasymLongrightarrow}\ \isabound{{\isasymDelta}}\ {\isasymturnstile}\ \isabound{{\isasymphi}}{\isacharsemicolon}{\kern0pt}\ \isabound{{\isasymDelta}}\ {\isasymturnstile}\ \isabound{j}\ \isactrlbold N{\isasymrbrakk}\ {\isasymLongrightarrow}\ \isabound{{\isasymDelta}}\ {\isasymturnstile}\ \isaconst{bsub}\ \isabound{j}\ \isavar{b}{\isasymrbrakk}\ {\isasymLongrightarrow}\ \isavar{{\isasymGamma}}\ {\isasymturnstile}\ \isactrlbold A\ \isactrlbold {\isasymcdot}\ {\isacharparenleft}{\kern0pt}\isactrlbold {\isasymlambda}\isavar{b}{\isacharparenright}{\kern0pt}}%
}%
\SNIP{Hybrids-Paper-Statements:context:hat-ord-0}{%
\isakeywordONE{context}\isamarkupfalse%
\ hat{\isacharunderscore}{\kern0pt}ord%
}%
\SNIP{Hybrids-Paper-Statements:thm:hat-ati-0}{%
\isakeywordONE{thm}\isamarkupfalse%
\ hat{\isacharunderscore}{\kern0pt}ati%
\isanewline%
}%
\SNIP{Hybrids-Paper-Statements:thm:hat-ati-1}{%
\isa{{\isasymlbrakk}\isaconst{wfcW}\ \isafree{W}\ \isavar{{\isasymGamma}}{\isacharsemicolon}{\kern0pt}\ \isafree{W}\ \isavar{f}{\isacharsemicolon}{\kern0pt}\ \isavar{{\isasymGamma}}\ {\isasymturnstile}\ \isactrlbold A\ \isactrlbold {\isasymcdot}\ {\isacharparenleft}{\kern0pt}\isactrlbold {\isasymlambda}{\isacharparenleft}{\kern0pt}{\isacharparenleft}{\kern0pt}{\isasymupharpoonleft}\isavar{f}{\isacharparenright}{\kern0pt}\ \isactrlbold {\isasymcdot}\ \isactrlbold v\isactrlsub {\isadigit{0}}\ \isactrlbold B{\isacharparenright}{\kern0pt}{\isacharparenright}{\kern0pt}{\isasymrbrakk}\ {\isasymLongrightarrow}\ \isavar{{\isasymGamma}}\ {\isasymturnstile}\ \isactrlbold A\ \isactrlbold {\isasymcdot}\ \isavar{f}\ \isactrlbold B}%
}%
\SNIP{Hybrids-Paper-Statements:thm:hat-psi-B-0}{%
\isakeywordONE{thm}\isamarkupfalse%
\ hat{\isacharunderscore}{\kern0pt}psi{\isacharunderscore}{\kern0pt}B%
\isanewline%
}%
\SNIP{Hybrids-Paper-Statements:thm:hat-psi-B-1}{%
\isa{{\isasymlbrakk}\isaconst{wfcW}\ \isafree{W}\ \isavar{{\isasymDelta}}{\isacharsemicolon}{\kern0pt}\ \isavar{{\isasymDelta}}\ {\isasymturnstile}\ \isactrlbold A\ \isactrlbold {\isasymcdot}\ {\isacharparenleft}{\kern0pt}\isactrlbold {\isasymlambda}{\isacharparenleft}{\kern0pt}{\isacharparenleft}{\kern0pt}{\isasymupharpoonleft}\isavar{f}{\isacharparenright}{\kern0pt}\ \isactrlbold {\isasymcdot}\ \isactrlbold v\isactrlsub {\isadigit{0}}\ \isactrlbold B{\isacharparenright}{\kern0pt}{\isacharparenright}{\kern0pt}{\isacharsemicolon}{\kern0pt}\ \isafree{W}\ \isavar{f}{\isacharsemicolon}{\kern0pt}\ \isavar{{\isasymDelta}}\ {\isasymturnstile}\ \isafree{sMem}\ \isavar{y}\ \isaconst{gml{\isacharunderscore}{\kern0pt}N}{\isasymrbrakk}\ {\isasymLongrightarrow}\ \isavar{{\isasymDelta}}\ {\isasymturnstile}\ \isaconst{hat{\isacharunderscore}{\kern0pt}psi}\ \isavar{f}\ \isavar{y}\ \isactrlbold B}%
}%
\SNIP{Hybrids-Paper-Statements:thm:hat-surj-N-0}{%
\isakeywordONE{thm}\isamarkupfalse%
\ hat{\isacharunderscore}{\kern0pt}surj{\isacharunderscore}{\kern0pt}N%
\isanewline%
}%
\SNIP{Hybrids-Paper-Statements:thm:hat-surj-N-1}{%
\isa{{\isasymlbrakk}\isaconst{wfcW}\ \isafree{W}\ \isavar{{\isasymDelta}}{\isacharsemicolon}{\kern0pt}\ \isavar{{\isasymDelta}}\ {\isasymturnstile}\ \isafree{sMem}\ \isavar{y}\ \isaconst{gml{\isacharunderscore}{\kern0pt}N}{\isasymrbrakk}\ {\isasymLongrightarrow}\ \isavar{{\isasymDelta}}\ {\isasymturnstile}\ \isaconst{hat{\isacharunderscore}{\kern0pt}surj}\ \isavar{y}}%
}%
\SNIP{Hybrids-Paper-Statements:context:rga-syntax+6-0}{%
\isakeywordONE{context}\isamarkupfalse%
\ rga{\isacharunderscore}{\kern0pt}syntax%
}%
\SNIP{Hybrids-Paper-Statements:thm:hat-ati-inf-sep-0}{%
\isakeywordONE{thm}\isamarkupfalse%
\ hat{\isacharunderscore}{\kern0pt}ati{\isacharunderscore}{\kern0pt}inf{\isacharunderscore}{\kern0pt}sep%
\isanewline%
}%
\SNIP{Hybrids-Paper-Statements:thm:hat-ati-inf-sep-1}{%
\isa{{\isasymlbrakk}\isaconst{PInf}\ {\isasymin}\ \isavar{gp}{\isacharsemicolon}{\kern0pt}\ \isaconst{PNind}\ {\isasymin}\ \isavar{gp}{\isacharsemicolon}{\kern0pt}\ \isaconst{PFound}\ {\isasymin}\ \isavar{gp}{\isasymrbrakk}\ {\isasymLongrightarrow}\ \isaconst{gzf{\isacharunderscore}{\kern0pt}ent}\ \isavar{gp}\ {\isasymemptyset}\ {\isacharparenleft}{\kern0pt}\isactrlbold A\ \isactrlbold {\isasymcdot}\ \isaconst{rga{\isachardot}{\kern0pt}ofam}\ \isavar{x}\ \isactrlbold B{\isacharparenright}{\kern0pt}\isasep\isanewline%
}%
\SNIP{Hybrids-Paper-Statements:thm:hat-ati-inf-sep-2}{%
\isaconst{gzf{\isacharunderscore}{\kern0pt}le}\ \isavar{gp}\ {\isacharbraceleft}{\kern0pt}\isaconst{PNind}{\isacharcomma}{\kern0pt}\ \isaconst{PFound}{\isacharbraceright}{\kern0pt}\ {\isasymLongrightarrow}\ {\isasymexists}\isabound{x}{\isachardot}{\kern0pt}\ \isabound{x}\ {\isasymin}\ {\isacharminus}{\kern0pt}\ \isaconst{diagK}\ {\isasymand}\ {\isasymnot}\ \isaconst{gzf{\isacharunderscore}{\kern0pt}ent}\ \isavar{gp}\ {\isasymemptyset}\ {\isacharparenleft}{\kern0pt}\isactrlbold A\ \isactrlbold {\isasymcdot}\ \isaconst{rga{\isachardot}{\kern0pt}ofam}\ \isabound{x}\ \isactrlbold B{\isacharparenright}{\kern0pt}}%
}%
\SNIP{Hybrids-Paper-Statements:thm:hat-gtgA-cert-unsound-0}{%
\isakeywordONE{thm}\isamarkupfalse%
\ hat{\isacharunderscore}{\kern0pt}gtgA{\isacharunderscore}{\kern0pt}cert{\isacharunderscore}{\kern0pt}unsound%
\isanewline%
}%
\SNIP{Hybrids-Paper-Statements:thm:hat-gtgA-cert-unsound-1}{%
\isa{{\isasymlbrakk}{\isasymAnd}\isabound{w}{\isachardot}{\kern0pt}\ \isavar{Tr}\ {\isacharparenleft}{\kern0pt}\isactrlbold A\ \isactrlbold {\isasymcdot}\ \isabound{w}{\isacharparenright}{\kern0pt}\ {\isasymLongrightarrow}\ \isaconst{gtg{\isacharunderscore}{\kern0pt}ent}\ \isaconst{UNIV}\ \isaconst{TwA}\ {\isacharbraceleft}{\kern0pt}{\isacharbar}{\kern0pt}\isactrlbold v\isactrlsub {\isadigit{0}}\ \isactrlbold N{\isacharbar}{\kern0pt}{\isacharbraceright}{\kern0pt}\ {\isacharparenleft}{\kern0pt}{\isacharparenleft}{\kern0pt}{\isasymupharpoonleft}\isabound{w}{\isacharparenright}{\kern0pt}\ \isactrlbold {\isasymcdot}\ \isactrlbold v\isactrlsub {\isadigit{0}}{\isacharparenright}{\kern0pt}{\isacharsemicolon}{\kern0pt}\ {\isasymAnd}\isabound{w}{\isachardot}{\kern0pt}\ \isavar{Fa}\ {\isacharparenleft}{\kern0pt}\isactrlbold A\ \isactrlbold {\isasymcdot}\ \isabound{w}{\isacharparenright}{\kern0pt}\ {\isasymLongrightarrow}\ {\isasymexists}\isabound{n}{\isachardot}{\kern0pt}\ \isavar{Fa}\ {\isacharparenleft}{\kern0pt}\isabound{w}\ \isactrlbold {\isasymcdot}\ {\isacharparenleft}{\kern0pt}\isactrlbold n\isabound{n}{\isacharparenright}{\kern0pt}{\isacharparenright}{\kern0pt}{\isacharsemicolon}{\kern0pt}\ {\isasymAnd}\isabound{a}\ \isabound{b}{\isachardot}{\kern0pt}\ \isavar{Tr}\ {\isacharparenleft}{\kern0pt}\isabound{a}\ \isactrlbold {\isasymor}\ \isabound{b}{\isacharparenright}{\kern0pt}\ {\isasymLongrightarrow}\ \isavar{Tr}\ \isabound{a}\ {\isasymor}\ \isavar{Tr}\ \isabound{b}{\isacharsemicolon}{\kern0pt}\ {\isasymAnd}\isabound{a}{\isachardot}{\kern0pt}\ \isavar{Tr}\ {\isacharparenleft}{\kern0pt}\isactrlbold {\isasymnot}\isabound{a}{\isacharparenright}{\kern0pt}\ {\isasymLongrightarrow}\ \isavar{Fa}\ \isabound{a}{\isacharsemicolon}{\kern0pt}\ {\isasymAnd}\isabound{t}{\isachardot}{\kern0pt}\ \isavar{Fa}\ \isabound{t}\ {\isasymLongrightarrow}\ {\isasymnot}\ \isavar{Tr}\ \isabound{t}{\isacharsemicolon}{\kern0pt}\ {\isasymAnd}\isabound{c}{\isachardot}{\kern0pt}\ \isaconst{prf{\isacharunderscore}{\kern0pt}derives{\isachardot}{\kern0pt}entails}\ \isaconst{rga{\isachardot}{\kern0pt}derives}\ {\isasymemptyset}\ \isabound{c}\ {\isasymLongrightarrow}\ \isavar{Tr}\ \isabound{c}{\isasymrbrakk}\ {\isasymLongrightarrow}\ {\isasymexists}\isabound{c}{\isachardot}{\kern0pt}\ \isaconst{wft}\ \isabound{c}\ {\isasymand}\ \isaconst{Syntax{\isacharunderscore}{\kern0pt}Term{\isachardot}{\kern0pt}closed}\ \isabound{c}\ {\isasymand}\ \isaconst{gtg{\isacharunderscore}{\kern0pt}ent}\ \isaconst{UNIV}\ \isaconst{TwA}\ {\isasymemptyset}\ \isabound{c}\ {\isasymand}\ {\isasymnot}\ \isavar{Tr}\ \isabound{c}}%
}%
\SNIP{Hybrids-Paper-Statements:thm:hat-gtgA-not-cert-sound-0}{%
\isakeywordONE{thm}\isamarkupfalse%
\ hat{\isacharunderscore}{\kern0pt}gtgA{\isacharunderscore}{\kern0pt}not{\isacharunderscore}{\kern0pt}cert{\isacharunderscore}{\kern0pt}sound%
\isanewline%
}%
\SNIP{Hybrids-Paper-Statements:thm:hat-gtgA-not-cert-sound-1}{%
\isa{{\isasymlbrakk}{\isasymAnd}\isabound{w}{\isachardot}{\kern0pt}\ \isavar{Tr}\ {\isacharparenleft}{\kern0pt}\isactrlbold A\ \isactrlbold {\isasymcdot}\ \isabound{w}{\isacharparenright}{\kern0pt}\ {\isasymLongrightarrow}\ \isaconst{gtg{\isacharunderscore}{\kern0pt}ent}\ \isaconst{UNIV}\ \isaconst{TwA}\ {\isacharbraceleft}{\kern0pt}{\isacharbar}{\kern0pt}\isactrlbold v\isactrlsub {\isadigit{0}}\ \isactrlbold N{\isacharbar}{\kern0pt}{\isacharbraceright}{\kern0pt}\ {\isacharparenleft}{\kern0pt}{\isacharparenleft}{\kern0pt}{\isasymupharpoonleft}\isabound{w}{\isacharparenright}{\kern0pt}\ \isactrlbold {\isasymcdot}\ \isactrlbold v\isactrlsub {\isadigit{0}}{\isacharparenright}{\kern0pt}{\isacharsemicolon}{\kern0pt}\ {\isasymAnd}\isabound{w}{\isachardot}{\kern0pt}\ \isavar{Fa}\ {\isacharparenleft}{\kern0pt}\isactrlbold A\ \isactrlbold {\isasymcdot}\ \isabound{w}{\isacharparenright}{\kern0pt}\ {\isasymLongrightarrow}\ {\isasymexists}\isabound{n}{\isachardot}{\kern0pt}\ \isavar{Fa}\ {\isacharparenleft}{\kern0pt}\isabound{w}\ \isactrlbold {\isasymcdot}\ {\isacharparenleft}{\kern0pt}\isactrlbold n\isabound{n}{\isacharparenright}{\kern0pt}{\isacharparenright}{\kern0pt}{\isacharsemicolon}{\kern0pt}\ {\isasymAnd}\isabound{a}\ \isabound{b}{\isachardot}{\kern0pt}\ \isavar{Tr}\ {\isacharparenleft}{\kern0pt}\isabound{a}\ \isactrlbold {\isasymor}\ \isabound{b}{\isacharparenright}{\kern0pt}\ {\isasymLongrightarrow}\ \isavar{Tr}\ \isabound{a}\ {\isasymor}\ \isavar{Tr}\ \isabound{b}{\isacharsemicolon}{\kern0pt}\ {\isasymAnd}\isabound{a}{\isachardot}{\kern0pt}\ \isavar{Tr}\ {\isacharparenleft}{\kern0pt}\isactrlbold {\isasymnot}\isabound{a}{\isacharparenright}{\kern0pt}\ {\isasymLongrightarrow}\ \isavar{Fa}\ \isabound{a}{\isacharsemicolon}{\kern0pt}\ {\isasymAnd}\isabound{t}{\isachardot}{\kern0pt}\ \isavar{Fa}\ \isabound{t}\ {\isasymLongrightarrow}\ {\isasymnot}\ \isavar{Tr}\ \isabound{t}{\isasymrbrakk}\ {\isasymLongrightarrow}\ {\isasymnot}\ {\isacharparenleft}{\kern0pt}{\isasymforall}\isabound{c}{\isachardot}{\kern0pt}\ \isaconst{gtg{\isacharunderscore}{\kern0pt}ent}\ \isaconst{UNIV}\ \isaconst{TwA}\ {\isasymemptyset}\ \isabound{c}\ {\isasymlongrightarrow}\ \isavar{Tr}\ \isabound{c}{\isacharparenright}{\kern0pt}}%
}%
\SNIP{Hybrids-Paper-Statements:thm:hat-gtgA-oga-0}{%
\isakeywordONE{thm}\isamarkupfalse%
\ hat{\isacharunderscore}{\kern0pt}gtgA{\isacharunderscore}{\kern0pt}oga%
\isanewline%
}%
\SNIP{Hybrids-Paper-Statements:thm:hat-gtgA-oga-1}{%
\isa{\isaconst{prf{\isacharunderscore}{\kern0pt}derives{\isachardot}{\kern0pt}entails}\ \isaconst{oga{\isachardot}{\kern0pt}derives}\ \isavar{{\isasymGamma}}\ \isavar{c}\ {\isasymLongrightarrow}\ \isaconst{gtg{\isacharunderscore}{\kern0pt}ent}\ \isaconst{UNIV}\ \isaconst{TwA}\ \isavar{{\isasymGamma}}\ \isavar{c}}%
}%
\SNIP{Hybrids-Paper-Statements:thm:hat-gtg-ati-0}{%
\isakeywordONE{thm}\isamarkupfalse%
\ hat{\isacharunderscore}{\kern0pt}gtg{\isacharunderscore}{\kern0pt}ati%
\isanewline%
}%
\SNIP{Hybrids-Paper-Statements:thm:hat-gtg-ati-1}{%
\isa{{\isasymlbrakk}\isaconst{PInf}\ {\isasymin}\ \isavar{gp}{\isacharsemicolon}{\kern0pt}\ \isaconst{PNind}\ {\isasymin}\ \isavar{gp}{\isacharsemicolon}{\kern0pt}\ \isaconst{PFound}\ {\isasymin}\ \isavar{gp}{\isacharsemicolon}{\kern0pt}\ \isaconst{wfcW}\ {\isacharparenleft}{\kern0pt}\isaconst{wftx}\ \isaconst{gzE}{\isacharparenright}{\kern0pt}\ \isavar{{\isasymGamma}}{\isacharsemicolon}{\kern0pt}\ \isaconst{gtg{\isacharunderscore}{\kern0pt}ent}\ \isavar{gp}\ \isavar{lv}\ \isavar{{\isasymGamma}}\ {\isacharparenleft}{\kern0pt}\isactrlbold A\ \isactrlbold {\isasymcdot}\ {\isacharparenleft}{\kern0pt}\isactrlbold {\isasymlambda}{\isacharparenleft}{\kern0pt}{\isacharparenleft}{\kern0pt}{\isasymupharpoonleft}\isavar{u}{\isacharparenright}{\kern0pt}\ \isactrlbold {\isasymcdot}\ \isactrlbold v\isactrlsub {\isadigit{0}}\ \isactrlbold B{\isacharparenright}{\kern0pt}{\isacharparenright}{\kern0pt}{\isacharparenright}{\kern0pt}{\isasymrbrakk}\ {\isasymLongrightarrow}\ \isaconst{gtg{\isacharunderscore}{\kern0pt}ent}\ \isavar{gp}\ \isavar{lv}\ \isavar{{\isasymGamma}}\ {\isacharparenleft}{\kern0pt}\isactrlbold A\ \isactrlbold {\isasymcdot}\ \isavar{u}\ \isactrlbold B{\isacharparenright}{\kern0pt}}%
}%
\SNIP{Hybrids-Paper-Statements:thm:hat-gtg-cert-unsound-0}{%
\isakeywordONE{thm}\isamarkupfalse%
\ hat{\isacharunderscore}{\kern0pt}gtg{\isacharunderscore}{\kern0pt}cert{\isacharunderscore}{\kern0pt}unsound%
\isanewline%
}%
\SNIP{Hybrids-Paper-Statements:thm:hat-gtg-cert-unsound-1}{%
\isa{{\isasymlbrakk}\isaconst{PInf}\ {\isasymin}\ \isavar{gp}{\isacharsemicolon}{\kern0pt}\ \isaconst{PNind}\ {\isasymin}\ \isavar{gp}{\isacharsemicolon}{\kern0pt}\ \isaconst{PFound}\ {\isasymin}\ \isavar{gp}{\isacharsemicolon}{\kern0pt}\ {\isasymAnd}\isabound{w}{\isachardot}{\kern0pt}\ \isavar{Tr}\ {\isacharparenleft}{\kern0pt}\isactrlbold A\ \isactrlbold {\isasymcdot}\ \isabound{w}{\isacharparenright}{\kern0pt}\ {\isasymLongrightarrow}\ \isaconst{gtg{\isacharunderscore}{\kern0pt}ent}\ \isavar{gp}\ \isavar{lv}\ {\isacharbraceleft}{\kern0pt}{\isacharbar}{\kern0pt}\isactrlbold v\isactrlsub {\isadigit{0}}\ \isactrlbold N{\isacharbar}{\kern0pt}{\isacharbraceright}{\kern0pt}\ {\isacharparenleft}{\kern0pt}{\isacharparenleft}{\kern0pt}{\isasymupharpoonleft}\isabound{w}{\isacharparenright}{\kern0pt}\ \isactrlbold {\isasymcdot}\ \isactrlbold v\isactrlsub {\isadigit{0}}{\isacharparenright}{\kern0pt}{\isacharsemicolon}{\kern0pt}\ {\isasymAnd}\isabound{w}{\isachardot}{\kern0pt}\ \isavar{Fa}\ {\isacharparenleft}{\kern0pt}\isactrlbold A\ \isactrlbold {\isasymcdot}\ \isabound{w}{\isacharparenright}{\kern0pt}\ {\isasymLongrightarrow}\ {\isasymexists}\isabound{n}{\isachardot}{\kern0pt}\ \isavar{Fa}\ {\isacharparenleft}{\kern0pt}\isabound{w}\ \isactrlbold {\isasymcdot}\ {\isacharparenleft}{\kern0pt}\isactrlbold n\isabound{n}{\isacharparenright}{\kern0pt}{\isacharparenright}{\kern0pt}{\isacharsemicolon}{\kern0pt}\ {\isasymAnd}\isabound{a}\ \isabound{b}{\isachardot}{\kern0pt}\ \isavar{Tr}\ {\isacharparenleft}{\kern0pt}\isabound{a}\ \isactrlbold {\isasymor}\ \isabound{b}{\isacharparenright}{\kern0pt}\ {\isasymLongrightarrow}\ \isavar{Tr}\ \isabound{a}\ {\isasymor}\ \isavar{Tr}\ \isabound{b}{\isacharsemicolon}{\kern0pt}\ {\isasymAnd}\isabound{a}{\isachardot}{\kern0pt}\ \isavar{Tr}\ {\isacharparenleft}{\kern0pt}\isactrlbold {\isasymnot}\isabound{a}{\isacharparenright}{\kern0pt}\ {\isasymLongrightarrow}\ \isavar{Fa}\ \isabound{a}{\isacharsemicolon}{\kern0pt}\ {\isasymAnd}\isabound{t}{\isachardot}{\kern0pt}\ \isavar{Fa}\ \isabound{t}\ {\isasymLongrightarrow}\ {\isasymnot}\ \isavar{Tr}\ \isabound{t}{\isacharsemicolon}{\kern0pt}\ {\isasymAnd}\isabound{c}{\isachardot}{\kern0pt}\ \isaconst{prf{\isacharunderscore}{\kern0pt}derives{\isachardot}{\kern0pt}entails}\ \isaconst{rga{\isachardot}{\kern0pt}derives}\ {\isasymemptyset}\ \isabound{c}\ {\isasymLongrightarrow}\ \isavar{Tr}\ \isabound{c}{\isasymrbrakk}\ {\isasymLongrightarrow}\ {\isasymexists}\isabound{c}{\isachardot}{\kern0pt}\ \isaconst{wft}\ \isabound{c}\ {\isasymand}\ \isaconst{Syntax{\isacharunderscore}{\kern0pt}Term{\isachardot}{\kern0pt}closed}\ \isabound{c}\ {\isasymand}\ \isaconst{gtg{\isacharunderscore}{\kern0pt}ent}\ \isavar{gp}\ \isavar{lv}\ {\isasymemptyset}\ \isabound{c}\ {\isasymand}\ {\isasymnot}\ \isavar{Tr}\ \isabound{c}}%
}%
\SNIP{Hybrids-Paper-Statements:thm:hat-gtg-not-cert-sound-0}{%
\isakeywordONE{thm}\isamarkupfalse%
\ hat{\isacharunderscore}{\kern0pt}gtg{\isacharunderscore}{\kern0pt}not{\isacharunderscore}{\kern0pt}cert{\isacharunderscore}{\kern0pt}sound%
\isanewline%
}%
\SNIP{Hybrids-Paper-Statements:thm:hat-gtg-not-cert-sound-1}{%
\isa{{\isasymlbrakk}\isaconst{PInf}\ {\isasymin}\ \isavar{gp}{\isacharsemicolon}{\kern0pt}\ \isaconst{PNind}\ {\isasymin}\ \isavar{gp}{\isacharsemicolon}{\kern0pt}\ \isaconst{PFound}\ {\isasymin}\ \isavar{gp}{\isacharsemicolon}{\kern0pt}\ {\isasymAnd}\isabound{w}{\isachardot}{\kern0pt}\ \isavar{Tr}\ {\isacharparenleft}{\kern0pt}\isactrlbold A\ \isactrlbold {\isasymcdot}\ \isabound{w}{\isacharparenright}{\kern0pt}\ {\isasymLongrightarrow}\ \isaconst{gtg{\isacharunderscore}{\kern0pt}ent}\ \isavar{gp}\ \isavar{lv}\ {\isacharbraceleft}{\kern0pt}{\isacharbar}{\kern0pt}\isactrlbold v\isactrlsub {\isadigit{0}}\ \isactrlbold N{\isacharbar}{\kern0pt}{\isacharbraceright}{\kern0pt}\ {\isacharparenleft}{\kern0pt}{\isacharparenleft}{\kern0pt}{\isasymupharpoonleft}\isabound{w}{\isacharparenright}{\kern0pt}\ \isactrlbold {\isasymcdot}\ \isactrlbold v\isactrlsub {\isadigit{0}}{\isacharparenright}{\kern0pt}{\isacharsemicolon}{\kern0pt}\ {\isasymAnd}\isabound{w}{\isachardot}{\kern0pt}\ \isavar{Fa}\ {\isacharparenleft}{\kern0pt}\isactrlbold A\ \isactrlbold {\isasymcdot}\ \isabound{w}{\isacharparenright}{\kern0pt}\ {\isasymLongrightarrow}\ {\isasymexists}\isabound{n}{\isachardot}{\kern0pt}\ \isavar{Fa}\ {\isacharparenleft}{\kern0pt}\isabound{w}\ \isactrlbold {\isasymcdot}\ {\isacharparenleft}{\kern0pt}\isactrlbold n\isabound{n}{\isacharparenright}{\kern0pt}{\isacharparenright}{\kern0pt}{\isacharsemicolon}{\kern0pt}\ {\isasymAnd}\isabound{a}\ \isabound{b}{\isachardot}{\kern0pt}\ \isavar{Tr}\ {\isacharparenleft}{\kern0pt}\isabound{a}\ \isactrlbold {\isasymor}\ \isabound{b}{\isacharparenright}{\kern0pt}\ {\isasymLongrightarrow}\ \isavar{Tr}\ \isabound{a}\ {\isasymor}\ \isavar{Tr}\ \isabound{b}{\isacharsemicolon}{\kern0pt}\ {\isasymAnd}\isabound{a}{\isachardot}{\kern0pt}\ \isavar{Tr}\ {\isacharparenleft}{\kern0pt}\isactrlbold {\isasymnot}\isabound{a}{\isacharparenright}{\kern0pt}\ {\isasymLongrightarrow}\ \isavar{Fa}\ \isabound{a}{\isacharsemicolon}{\kern0pt}\ {\isasymAnd}\isabound{t}{\isachardot}{\kern0pt}\ \isavar{Fa}\ \isabound{t}\ {\isasymLongrightarrow}\ {\isasymnot}\ \isavar{Tr}\ \isabound{t}{\isasymrbrakk}\ {\isasymLongrightarrow}\ {\isasymnot}\ {\isacharparenleft}{\kern0pt}{\isasymforall}\isabound{c}{\isachardot}{\kern0pt}\ \isaconst{gtg{\isacharunderscore}{\kern0pt}ent}\ \isavar{gp}\ \isavar{lv}\ {\isasymemptyset}\ \isabound{c}\ {\isasymlongrightarrow}\ \isavar{Tr}\ \isabound{c}{\isacharparenright}{\kern0pt}}%
}%
\SNIP{Hybrids-Paper-Statements:thm:hat-gtg-oga-0}{%
\isakeywordONE{thm}\isamarkupfalse%
\ hat{\isacharunderscore}{\kern0pt}gtg{\isacharunderscore}{\kern0pt}oga%
\isanewline%
}%
\SNIP{Hybrids-Paper-Statements:thm:hat-gtg-oga-1}{%
\isa{{\isasymlbrakk}\isaconst{PInf}\ {\isasymin}\ \isavar{gp}{\isacharsemicolon}{\kern0pt}\ \isaconst{PNind}\ {\isasymin}\ \isavar{gp}{\isacharsemicolon}{\kern0pt}\ \isaconst{PFound}\ {\isasymin}\ \isavar{gp}{\isacharsemicolon}{\kern0pt}\ \isaconst{prf{\isacharunderscore}{\kern0pt}derives{\isachardot}{\kern0pt}entails}\ \isaconst{oga{\isachardot}{\kern0pt}derives}\ \isavar{{\isasymGamma}}\ \isavar{c}{\isasymrbrakk}\ {\isasymLongrightarrow}\ \isaconst{gtg{\isacharunderscore}{\kern0pt}ent}\ \isavar{gp}\ \isavar{lv}\ \isavar{{\isasymGamma}}\ \isavar{c}}%
}%
\SNIP{Hybrids-Paper-Statements:thm:hat-gtg-re-0}{%
\isakeywordONE{thm}\isamarkupfalse%
\ hat{\isacharunderscore}{\kern0pt}gtg{\isacharunderscore}{\kern0pt}re%
\isanewline%
}%
\SNIP{Hybrids-Paper-Statements:thm:hat-gtg-re-1}{%
\isa{\isaconst{renp}\ {\isacharparenleft}{\kern0pt}{\isasymlambda}\isabound{x}{\isachardot}{\kern0pt}\ \isaconst{gtg{\isacharunderscore}{\kern0pt}ent}\ \isavar{gp}\ \isavar{lv}\ {\isasymemptyset}\ {\isacharparenleft}{\kern0pt}\isaconst{rga{\isachardot}{\kern0pt}ouniv}\ \isabound{x}{\isacharparenright}{\kern0pt}{\isacharparenright}{\kern0pt}}%
}%
\SNIP{Hybrids-Paper-Statements:thm:hat-gzf-ati-0}{%
\isakeywordONE{thm}\isamarkupfalse%
\ hat{\isacharunderscore}{\kern0pt}gzf{\isacharunderscore}{\kern0pt}ati%
\isanewline%
}%
\SNIP{Hybrids-Paper-Statements:thm:hat-gzf-ati-1}{%
\isa{{\isasymlbrakk}\isaconst{PInf}\ {\isasymin}\ \isavar{gp}{\isacharsemicolon}{\kern0pt}\ \isaconst{PNind}\ {\isasymin}\ \isavar{gp}{\isacharsemicolon}{\kern0pt}\ \isaconst{PFound}\ {\isasymin}\ \isavar{gp}{\isacharsemicolon}{\kern0pt}\ \isaconst{wfcW}\ {\isacharparenleft}{\kern0pt}\isaconst{wftx}\ \isaconst{gzE}{\isacharparenright}{\kern0pt}\ \isavar{{\isasymGamma}}{\isacharsemicolon}{\kern0pt}\ \isaconst{gzf{\isacharunderscore}{\kern0pt}ent}\ \isavar{gp}\ \isavar{{\isasymGamma}}\ {\isacharparenleft}{\kern0pt}\isactrlbold A\ \isactrlbold {\isasymcdot}\ {\isacharparenleft}{\kern0pt}\isactrlbold {\isasymlambda}{\isacharparenleft}{\kern0pt}{\isacharparenleft}{\kern0pt}{\isasymupharpoonleft}\isavar{u}{\isacharparenright}{\kern0pt}\ \isactrlbold {\isasymcdot}\ \isactrlbold v\isactrlsub {\isadigit{0}}\ \isactrlbold B{\isacharparenright}{\kern0pt}{\isacharparenright}{\kern0pt}{\isacharparenright}{\kern0pt}{\isasymrbrakk}\ {\isasymLongrightarrow}\ \isaconst{gzf{\isacharunderscore}{\kern0pt}ent}\ \isavar{gp}\ \isavar{{\isasymGamma}}\ {\isacharparenleft}{\kern0pt}\isactrlbold A\ \isactrlbold {\isasymcdot}\ \isavar{u}\ \isactrlbold B{\isacharparenright}{\kern0pt}}%
}%
\SNIP{Hybrids-Paper-Statements:thm:hat-gzf-cert-unsound-0}{%
\isakeywordONE{thm}\isamarkupfalse%
\ hat{\isacharunderscore}{\kern0pt}gzf{\isacharunderscore}{\kern0pt}cert{\isacharunderscore}{\kern0pt}unsound%
\isanewline%
}%
\SNIP{Hybrids-Paper-Statements:thm:hat-gzf-cert-unsound-1}{%
\isa{{\isasymlbrakk}\isaconst{PInf}\ {\isasymin}\ \isavar{gp}{\isacharsemicolon}{\kern0pt}\ \isaconst{PNind}\ {\isasymin}\ \isavar{gp}{\isacharsemicolon}{\kern0pt}\ \isaconst{PFound}\ {\isasymin}\ \isavar{gp}{\isacharsemicolon}{\kern0pt}\ {\isasymAnd}\isabound{w}{\isachardot}{\kern0pt}\ \isavar{Tr}\ {\isacharparenleft}{\kern0pt}\isactrlbold A\ \isactrlbold {\isasymcdot}\ \isabound{w}{\isacharparenright}{\kern0pt}\ {\isasymLongrightarrow}\ \isaconst{gzf{\isacharunderscore}{\kern0pt}ent}\ \isavar{gp}\ {\isacharbraceleft}{\kern0pt}{\isacharbar}{\kern0pt}\isactrlbold v\isactrlsub {\isadigit{0}}\ \isactrlbold N{\isacharbar}{\kern0pt}{\isacharbraceright}{\kern0pt}\ {\isacharparenleft}{\kern0pt}{\isacharparenleft}{\kern0pt}{\isasymupharpoonleft}\isabound{w}{\isacharparenright}{\kern0pt}\ \isactrlbold {\isasymcdot}\ \isactrlbold v\isactrlsub {\isadigit{0}}{\isacharparenright}{\kern0pt}{\isacharsemicolon}{\kern0pt}\ {\isasymAnd}\isabound{w}{\isachardot}{\kern0pt}\ \isavar{Fa}\ {\isacharparenleft}{\kern0pt}\isactrlbold A\ \isactrlbold {\isasymcdot}\ \isabound{w}{\isacharparenright}{\kern0pt}\ {\isasymLongrightarrow}\ {\isasymexists}\isabound{n}{\isachardot}{\kern0pt}\ \isavar{Fa}\ {\isacharparenleft}{\kern0pt}\isabound{w}\ \isactrlbold {\isasymcdot}\ {\isacharparenleft}{\kern0pt}\isactrlbold n\isabound{n}{\isacharparenright}{\kern0pt}{\isacharparenright}{\kern0pt}{\isacharsemicolon}{\kern0pt}\ {\isasymAnd}\isabound{a}\ \isabound{b}{\isachardot}{\kern0pt}\ \isavar{Tr}\ {\isacharparenleft}{\kern0pt}\isabound{a}\ \isactrlbold {\isasymor}\ \isabound{b}{\isacharparenright}{\kern0pt}\ {\isasymLongrightarrow}\ \isavar{Tr}\ \isabound{a}\ {\isasymor}\ \isavar{Tr}\ \isabound{b}{\isacharsemicolon}{\kern0pt}\ {\isasymAnd}\isabound{a}{\isachardot}{\kern0pt}\ \isavar{Tr}\ {\isacharparenleft}{\kern0pt}\isactrlbold {\isasymnot}\isabound{a}{\isacharparenright}{\kern0pt}\ {\isasymLongrightarrow}\ \isavar{Fa}\ \isabound{a}{\isacharsemicolon}{\kern0pt}\ {\isasymAnd}\isabound{t}{\isachardot}{\kern0pt}\ \isavar{Fa}\ \isabound{t}\ {\isasymLongrightarrow}\ {\isasymnot}\ \isavar{Tr}\ \isabound{t}{\isacharsemicolon}{\kern0pt}\ {\isasymAnd}\isabound{c}{\isachardot}{\kern0pt}\ \isaconst{prf{\isacharunderscore}{\kern0pt}derives{\isachardot}{\kern0pt}entails}\ \isaconst{rga{\isachardot}{\kern0pt}derives}\ {\isasymemptyset}\ \isabound{c}\ {\isasymLongrightarrow}\ \isavar{Tr}\ \isabound{c}{\isasymrbrakk}\ {\isasymLongrightarrow}\ {\isasymexists}\isabound{c}{\isachardot}{\kern0pt}\ \isaconst{wft}\ \isabound{c}\ {\isasymand}\ \isaconst{Syntax{\isacharunderscore}{\kern0pt}Term{\isachardot}{\kern0pt}closed}\ \isabound{c}\ {\isasymand}\ \isaconst{gzf{\isacharunderscore}{\kern0pt}ent}\ \isavar{gp}\ {\isasymemptyset}\ \isabound{c}\ {\isasymand}\ {\isasymnot}\ \isavar{Tr}\ \isabound{c}}%
}%
\SNIP{Hybrids-Paper-Statements:thm:hat-gzf-not-cert-sound-0}{%
\isakeywordONE{thm}\isamarkupfalse%
\ hat{\isacharunderscore}{\kern0pt}gzf{\isacharunderscore}{\kern0pt}not{\isacharunderscore}{\kern0pt}cert{\isacharunderscore}{\kern0pt}sound%
\isanewline%
}%
\SNIP{Hybrids-Paper-Statements:thm:hat-gzf-not-cert-sound-1}{%
\isa{{\isasymlbrakk}\isaconst{PInf}\ {\isasymin}\ \isavar{gp}{\isacharsemicolon}{\kern0pt}\ \isaconst{PNind}\ {\isasymin}\ \isavar{gp}{\isacharsemicolon}{\kern0pt}\ \isaconst{PFound}\ {\isasymin}\ \isavar{gp}{\isacharsemicolon}{\kern0pt}\ {\isasymAnd}\isabound{w}{\isachardot}{\kern0pt}\ \isavar{Tr}\ {\isacharparenleft}{\kern0pt}\isactrlbold A\ \isactrlbold {\isasymcdot}\ \isabound{w}{\isacharparenright}{\kern0pt}\ {\isasymLongrightarrow}\ \isaconst{gzf{\isacharunderscore}{\kern0pt}ent}\ \isavar{gp}\ {\isacharbraceleft}{\kern0pt}{\isacharbar}{\kern0pt}\isactrlbold v\isactrlsub {\isadigit{0}}\ \isactrlbold N{\isacharbar}{\kern0pt}{\isacharbraceright}{\kern0pt}\ {\isacharparenleft}{\kern0pt}{\isacharparenleft}{\kern0pt}{\isasymupharpoonleft}\isabound{w}{\isacharparenright}{\kern0pt}\ \isactrlbold {\isasymcdot}\ \isactrlbold v\isactrlsub {\isadigit{0}}{\isacharparenright}{\kern0pt}{\isacharsemicolon}{\kern0pt}\ {\isasymAnd}\isabound{w}{\isachardot}{\kern0pt}\ \isavar{Fa}\ {\isacharparenleft}{\kern0pt}\isactrlbold A\ \isactrlbold {\isasymcdot}\ \isabound{w}{\isacharparenright}{\kern0pt}\ {\isasymLongrightarrow}\ {\isasymexists}\isabound{n}{\isachardot}{\kern0pt}\ \isavar{Fa}\ {\isacharparenleft}{\kern0pt}\isabound{w}\ \isactrlbold {\isasymcdot}\ {\isacharparenleft}{\kern0pt}\isactrlbold n\isabound{n}{\isacharparenright}{\kern0pt}{\isacharparenright}{\kern0pt}{\isacharsemicolon}{\kern0pt}\ {\isasymAnd}\isabound{a}\ \isabound{b}{\isachardot}{\kern0pt}\ \isavar{Tr}\ {\isacharparenleft}{\kern0pt}\isabound{a}\ \isactrlbold {\isasymor}\ \isabound{b}{\isacharparenright}{\kern0pt}\ {\isasymLongrightarrow}\ \isavar{Tr}\ \isabound{a}\ {\isasymor}\ \isavar{Tr}\ \isabound{b}{\isacharsemicolon}{\kern0pt}\ {\isasymAnd}\isabound{a}{\isachardot}{\kern0pt}\ \isavar{Tr}\ {\isacharparenleft}{\kern0pt}\isactrlbold {\isasymnot}\isabound{a}{\isacharparenright}{\kern0pt}\ {\isasymLongrightarrow}\ \isavar{Fa}\ \isabound{a}{\isacharsemicolon}{\kern0pt}\ {\isasymAnd}\isabound{t}{\isachardot}{\kern0pt}\ \isavar{Fa}\ \isabound{t}\ {\isasymLongrightarrow}\ {\isasymnot}\ \isavar{Tr}\ \isabound{t}{\isasymrbrakk}\ {\isasymLongrightarrow}\ {\isasymnot}\ {\isacharparenleft}{\kern0pt}{\isasymforall}\isabound{c}{\isachardot}{\kern0pt}\ \isaconst{gzf{\isacharunderscore}{\kern0pt}ent}\ \isavar{gp}\ {\isasymemptyset}\ \isabound{c}\ {\isasymlongrightarrow}\ \isavar{Tr}\ \isabound{c}{\isacharparenright}{\kern0pt}}%
}%
\SNIP{Hybrids-Paper-Statements:thm:hat-gzf-oga-0}{%
\isakeywordONE{thm}\isamarkupfalse%
\ hat{\isacharunderscore}{\kern0pt}gzf{\isacharunderscore}{\kern0pt}oga%
\isanewline%
}%
\SNIP{Hybrids-Paper-Statements:thm:hat-gzf-oga-1}{%
\isa{{\isasymlbrakk}\isaconst{PInf}\ {\isasymin}\ \isavar{gp}{\isacharsemicolon}{\kern0pt}\ \isaconst{PNind}\ {\isasymin}\ \isavar{gp}{\isacharsemicolon}{\kern0pt}\ \isaconst{PFound}\ {\isasymin}\ \isavar{gp}{\isacharsemicolon}{\kern0pt}\ \isaconst{prf{\isacharunderscore}{\kern0pt}derives{\isachardot}{\kern0pt}entails}\ \isaconst{oga{\isachardot}{\kern0pt}derives}\ \isavar{{\isasymGamma}}\ \isavar{c}{\isasymrbrakk}\ {\isasymLongrightarrow}\ \isaconst{gzf{\isacharunderscore}{\kern0pt}ent}\ \isavar{gp}\ \isavar{{\isasymGamma}}\ \isavar{c}}%
}%
\SNIP{Hybrids-Paper-Statements:thm:hat-hft-id-0}{%
\isakeywordONE{thm}\isamarkupfalse%
\ hat{\isacharunderscore}{\kern0pt}hft{\isacharunderscore}{\kern0pt}id%
\isanewline%
}%
\SNIP{Hybrids-Paper-Statements:thm:hat-hft-id-1}{%
\isa{\isaconst{wft}\ \isavar{c}\ {\isasymLongrightarrow}\ \isaconst{gpg{\isacharunderscore}{\kern0pt}hft}\ \isavar{c}\ {\isacharequal}{\kern0pt}\ \isavar{c}}%
}%
\SNIP{Hybrids-Paper-Statements:thm:hat-nf-ati-not-admissible-0}{%
\isakeywordONE{thm}\isamarkupfalse%
\ hat{\isacharunderscore}{\kern0pt}nf{\isacharunderscore}{\kern0pt}ati{\isacharunderscore}{\kern0pt}not{\isacharunderscore}{\kern0pt}admissible%
\isanewline%
}%
\SNIP{Hybrids-Paper-Statements:thm:hat-nf-ati-not-admissible-1}{%
\isa{\isaconst{gzf{\isacharunderscore}{\kern0pt}le}\ \isavar{gp}\ {\isacharbraceleft}{\kern0pt}\isaconst{PNind}{\isacharcomma}{\kern0pt}\ \isaconst{PFound}{\isacharbraceright}{\kern0pt}\ {\isasymLongrightarrow}\ {\isasymnot}\ {\isacharparenleft}{\kern0pt}{\isasymforall}\isabound{{\isasymGamma}}\ \isabound{u}{\isachardot}{\kern0pt}\ \isaconst{gzf{\isacharunderscore}{\kern0pt}ent}\ \isavar{gp}\ \isabound{{\isasymGamma}}\ {\isacharparenleft}{\kern0pt}\isactrlbold A\ \isactrlbold {\isasymcdot}\ {\isacharparenleft}{\kern0pt}\isactrlbold {\isasymlambda}{\isacharparenleft}{\kern0pt}{\isacharparenleft}{\kern0pt}{\isasymupharpoonleft}\isabound{u}{\isacharparenright}{\kern0pt}\ \isactrlbold {\isasymcdot}\ \isactrlbold v\isactrlsub {\isadigit{0}}\ \isactrlbold B{\isacharparenright}{\kern0pt}{\isacharparenright}{\kern0pt}{\isacharparenright}{\kern0pt}\ {\isasymlongrightarrow}\ \isaconst{gzf{\isacharunderscore}{\kern0pt}ent}\ \isavar{gp}\ \isabound{{\isasymGamma}}\ {\isacharparenleft}{\kern0pt}\isactrlbold A\ \isactrlbold {\isasymcdot}\ \isabound{u}\ \isactrlbold B{\isacharparenright}{\kern0pt}{\isacharparenright}{\kern0pt}}%
}%
\SNIP{Hybrids-Paper-Statements:thm:hat-nf-not-dec-0}{%
\isakeywordONE{thm}\isamarkupfalse%
\ hat{\isacharunderscore}{\kern0pt}nf{\isacharunderscore}{\kern0pt}not{\isacharunderscore}{\kern0pt}dec%
\isanewline%
}%
\SNIP{Hybrids-Paper-Statements:thm:hat-nf-not-dec-1}{%
\isa{\isaconst{gzf{\isacharunderscore}{\kern0pt}le}\ \isavar{gp}\ {\isacharbraceleft}{\kern0pt}\isaconst{PNind}{\isacharcomma}{\kern0pt}\ \isaconst{PFound}{\isacharbraceright}{\kern0pt}\ {\isasymLongrightarrow}\ {\isasymexists}\isabound{x}{\isachardot}{\kern0pt}\ \isabound{x}\ {\isasymin}\ {\isacharminus}{\kern0pt}\ \isaconst{diagK}\ {\isasymand}\ {\isasymnot}\ \isaconst{gzf{\isacharunderscore}{\kern0pt}ent}\ \isavar{gp}\ {\isasymemptyset}\ {\isacharparenleft}{\kern0pt}\isactrlbold A\ \isactrlbold {\isasymcdot}\ \isaconst{rga{\isachardot}{\kern0pt}ofam}\ \isabound{x}\ \isactrlbold B{\isacharparenright}{\kern0pt}}%
}%
\SNIP{Hybrids-Paper-Statements:thm:cz-gzf-zfa-inf-0}{%
\isakeywordONE{thm}\isamarkupfalse%
\ cz{\isacharunderscore}{\kern0pt}gzf{\isacharunderscore}{\kern0pt}zfa{\isacharunderscore}{\kern0pt}inf%
\isanewline%
}%
\SNIP{Hybrids-Paper-Statements:thm:cz-gzf-zfa-inf-1}{%
\isa{{\isasymlbrakk}\isaconst{PNind}\ {\isasymin}\ \isavar{gp}{\isacharsemicolon}{\kern0pt}\ \isaconst{PSati}\ {\isasymin}\ \isavar{gp}{\isacharsemicolon}{\kern0pt}\ \isaconst{PInf}\ {\isasymin}\ \isavar{gp}{\isasymrbrakk}\ {\isasymLongrightarrow}\ \isaconst{cz{\isacharunderscore}{\kern0pt}zfa{\isacharunderscore}{\kern0pt}inf}\ \isaconst{gzS}\ \isaconst{gzEq}\ \isaconst{gzMem}\ \isaconst{gzAll}\ {\isacharparenleft}{\kern0pt}\isaconst{wftx}\ \isaconst{gzE}{\isacharparenright}{\kern0pt}\ {\isacharparenleft}{\kern0pt}\isaconst{hstepx}\ \isaconst{gzE}{\isacharparenright}{\kern0pt}\ {\isacharparenleft}{\kern0pt}\isaconst{gzf{\isacharunderscore}{\kern0pt}ent}\ \isavar{gp}{\isacharparenright}{\kern0pt}\ \isaconst{gzPair}\ \isaconst{gzUni}\ \isaconst{gzSep}\ \isaconst{gzEmp}\ \isaconst{gzRep}\ \isaconst{gzPow}\ \isaconst{gzCh}\ \isaconst{gzOmg}}%
}%
\SNIP{Hybrids-Paper-Statements:thm:cz-zf-consistent-of-internalS-0}{%
\isakeywordONE{thm}\isamarkupfalse%
\ cz{\isacharunderscore}{\kern0pt}zf{\isacharunderscore}{\kern0pt}consistent{\isacharunderscore}{\kern0pt}of{\isacharunderscore}{\kern0pt}internalS%
\isanewline%
}%
\SNIP{Hybrids-Paper-Statements:thm:cz-zf-consistent-of-internalS-1}{%
\isa{{\isasymlbrakk}\isaconst{PNind}\ {\isasymin}\ \isavar{gp}{\isacharsemicolon}{\kern0pt}\ \isaconst{PSati}\ {\isasymin}\ \isavar{gp}{\isacharsemicolon}{\kern0pt}\ \isaconst{PInf}\ {\isasymin}\ \isavar{gp}{\isacharsemicolon}{\kern0pt}\ {\isasymnot}\ \isaconst{gzf{\isacharunderscore}{\kern0pt}ent}\ \isavar{gp}\ {\isacharbraceleft}{\kern0pt}{\isacharbar}{\kern0pt}{\isacharbar}{\kern0pt}{\isacharbraceright}{\kern0pt}\ {\isacharparenleft}{\kern0pt}\isactrlbold {\isadigit{0}}\ \isactrlbold {\isacharequal}{\kern0pt}\ \isactrlbold {\isadigit{1}}{\isacharparenright}{\kern0pt}{\isasymrbrakk}\ {\isasymLongrightarrow}\ {\isasymnexists}\isabound{P}{\isachardot}{\kern0pt}\ \isaconst{prf{\isacharunderscore}{\kern0pt}derives{\isachardot}{\kern0pt}valid}\ {\isacharparenleft}{\kern0pt}\isaconst{zf{\isacharunderscore}{\kern0pt}syntax{\isachardot}{\kern0pt}derives}\ {\isasymlbrace}\isaconst{roNot}{\isasymrbrace}\ {\isasymlbrace}\isaconst{roOr}{\isasymrbrace}\ {\isasymlbrace}\isaconst{roEq}{\isasymrbrace}\ {\isadigit{1}}{\isadigit{0}}\ {\isadigit{1}}{\isadigit{1}}\ \isavar{wac}{\isacharparenright}{\kern0pt}\ \isabound{P}\ {\isasymand}\ \isaconst{zf{\isacharunderscore}{\kern0pt}syntax{\isachardot}{\kern0pt}zz{\isacharunderscore}{\kern0pt}zwf{\isacharunderscore}{\kern0pt}prf}\ {\isasymlbrace}\isaconst{roNot}{\isasymrbrace}\ {\isasymlbrace}\isaconst{roOr}{\isasymrbrace}\ {\isasymlbrace}\isaconst{roEq}{\isasymrbrace}\ {\isadigit{1}}{\isadigit{0}}\ {\isadigit{1}}{\isadigit{1}}\ \isabound{P}\ {\isasymand}\ \isabound{P}\ {\isasymC}{\isasymlbrakk}{\isacharbraceleft}{\kern0pt}{\isacharbar}{\kern0pt}{\isacharbar}{\kern0pt}{\isacharbraceright}{\kern0pt}\ {\isasymturnstile}\ \isactrlbold {\isasymnot}\isactrlbold v\isactrlsub {\isadigit{0}}\ \isactrlbold {\isacharequal}{\kern0pt}\ \isactrlbold v\isactrlsub {\isadigit{0}}{\isasymrbrakk}}%
}%
\SNIP{Hybrids-Paper-Statements:thm:cz-zf-transfer-internalS-fin-0}{%
\isakeywordONE{thm}\isamarkupfalse%
\ cz{\isacharunderscore}{\kern0pt}zf{\isacharunderscore}{\kern0pt}transfer{\isacharunderscore}{\kern0pt}internalS{\isacharunderscore}{\kern0pt}fin%
\isanewline%
}%
\SNIP{Hybrids-Paper-Statements:thm:cz-zf-transfer-internalS-fin-1}{%
\isa{{\isasymlbrakk}\isaconst{PNind}\ {\isasymin}\ \isavar{gp}{\isacharsemicolon}{\kern0pt}\ \isaconst{PSati}\ {\isasymin}\ \isavar{gp}{\isacharsemicolon}{\kern0pt}\ \isaconst{prf{\isacharunderscore}{\kern0pt}derives{\isachardot}{\kern0pt}valid}\ {\isacharparenleft}{\kern0pt}\isaconst{gz{\isacharunderscore}{\kern0pt}zder}\ \isavar{Dn}\ {\isacharparenleft}{\kern0pt}{\isasymlambda}\isabound{c}{\isachardot}{\kern0pt}\ \isabound{c}\ {\isasymnoteq}\ \isaconst{zf{\isacharunderscore}{\kern0pt}syntax{\isachardot}{\kern0pt}zf{\isacharunderscore}{\kern0pt}inf}\ {\isasymlbrace}\isaconst{roNot}{\isasymrbrace}\ {\isasymlbrace}\isaconst{roOr}{\isasymrbrace}\ {\isasymlbrace}\isaconst{roEq}{\isasymrbrace}\ {\isadigit{1}}{\isadigit{0}}\ {\isadigit{1}}{\isadigit{1}}{\isacharparenright}{\kern0pt}\ \isavar{wac}{\isacharparenright}{\kern0pt}\ \isavar{P}{\isacharsemicolon}{\kern0pt}\ \isaconst{zf{\isacharunderscore}{\kern0pt}syntax{\isachardot}{\kern0pt}zz{\isacharunderscore}{\kern0pt}zwf{\isacharunderscore}{\kern0pt}prf}\ {\isasymlbrace}\isaconst{roNot}{\isasymrbrace}\ {\isasymlbrace}\isaconst{roOr}{\isasymrbrace}\ {\isasymlbrace}\isaconst{roEq}{\isasymrbrace}\ {\isadigit{1}}{\isadigit{0}}\ {\isadigit{1}}{\isadigit{1}}\ \isavar{P}{\isacharsemicolon}{\kern0pt}\ \isavar{P}\ {\isasymC}{\isasymlbrakk}{\isacharbraceleft}{\kern0pt}{\isacharbar}{\kern0pt}{\isacharbar}{\kern0pt}{\isacharbraceright}{\kern0pt}\ {\isasymturnstile}\ \isactrlbold {\isasymnot}\isactrlbold v\isactrlsub {\isadigit{0}}\ \isactrlbold {\isacharequal}{\kern0pt}\ \isactrlbold v\isactrlsub {\isadigit{0}}{\isasymrbrakk}{\isasymrbrakk}\ {\isasymLongrightarrow}\ \isaconst{gzf{\isacharunderscore}{\kern0pt}ent}\ \isavar{gp}\ {\isacharbraceleft}{\kern0pt}{\isacharbar}{\kern0pt}{\isacharbar}{\kern0pt}{\isacharbraceright}{\kern0pt}\ {\isacharparenleft}{\kern0pt}\isactrlbold {\isadigit{0}}\ \isactrlbold {\isacharequal}{\kern0pt}\ \isactrlbold {\isadigit{1}}{\isacharparenright}{\kern0pt}}%
}%
\SNIP{Hybrids-Paper-Statements:thm:gml-fin-fin0-ent-0}{%
\isakeywordONE{thm}\isamarkupfalse%
\ gml{\isacharunderscore}{\kern0pt}fin{\isacharunderscore}{\kern0pt}fin{\isadigit{0}}{\isacharunderscore}{\kern0pt}ent%
\isanewline%
}%
\SNIP{Hybrids-Paper-Statements:thm:gml-fin-fin0-ent-1}{%
\isa{\isaconst{gml{\isacharunderscore}{\kern0pt}der{\isacharunderscore}{\kern0pt}fin}\ {\isacharparenleft}{\kern0pt}\isaconst{JEl}\ {\isacharbrackleft}{\kern0pt}{\isacharbrackright}{\kern0pt}\ \isavar{c}\ {\isacharparenleft}{\kern0pt}\isaconst{gmlFin}\ {\isadigit{0}}{\isacharparenright}{\kern0pt}{\isacharparenright}{\kern0pt}\ {\isasymLongrightarrow}\ \isaconst{gzf{\isacharunderscore}{\kern0pt}ent}\ \isavar{gp}\ {\isacharbraceleft}{\kern0pt}{\isacharbar}{\kern0pt}{\isacharbar}{\kern0pt}{\isacharbraceright}{\kern0pt}\ {\isacharparenleft}{\kern0pt}\isactrlbold {\isadigit{0}}\ \isactrlbold {\isacharequal}{\kern0pt}\ \isactrlbold {\isadigit{1}}{\isacharparenright}{\kern0pt}}%
}%
\SNIP{Hybrids-Paper-Statements:thm:gml-fin-neq-ent-0}{%
\isakeywordONE{thm}\isamarkupfalse%
\ gml{\isacharunderscore}{\kern0pt}fin{\isacharunderscore}{\kern0pt}neq{\isacharunderscore}{\kern0pt}ent%
\isanewline%
}%
\SNIP{Hybrids-Paper-Statements:thm:gml-fin-neq-ent-1}{%
\isa{\isaconst{gml{\isacharunderscore}{\kern0pt}der{\isacharunderscore}{\kern0pt}fin}\ {\isacharparenleft}{\kern0pt}\isaconst{JElEq}\ {\isacharbrackleft}{\kern0pt}{\isacharbrackright}{\kern0pt}\ {\isacharparenleft}{\kern0pt}\isaconst{gmlFinEl}\ {\isadigit{2}}\ {\isadigit{0}}{\isacharparenright}{\kern0pt}\ {\isacharparenleft}{\kern0pt}\isaconst{gmlFinEl}\ {\isadigit{2}}\ {\isadigit{1}}{\isacharparenright}{\kern0pt}\ {\isacharparenleft}{\kern0pt}\isaconst{gmlFin}\ {\isadigit{2}}{\isacharparenright}{\kern0pt}{\isacharparenright}{\kern0pt}\ {\isasymLongrightarrow}\ \isaconst{gzf{\isacharunderscore}{\kern0pt}ent}\ \isavar{gp}\ {\isacharbraceleft}{\kern0pt}{\isacharbar}{\kern0pt}{\isacharbar}{\kern0pt}{\isacharbraceright}{\kern0pt}\ {\isacharparenleft}{\kern0pt}\isactrlbold {\isadigit{0}}\ \isactrlbold {\isacharequal}{\kern0pt}\ \isactrlbold {\isadigit{1}}{\isacharparenright}{\kern0pt}}%
}%
\SNIP{Hybrids-Paper-Statements:thm:gml-nat-gzf-0}{%
\isakeywordONE{thm}\isamarkupfalse%
\ gml{\isacharunderscore}{\kern0pt}nat{\isacharunderscore}{\kern0pt}gzf%
\isanewline%
}%
\SNIP{Hybrids-Paper-Statements:thm:gml-nat-gzf-1}{%
\isa{\isaconst{PInf}\ {\isasymin}\ \isavar{gp}\ {\isasymLongrightarrow}\ \isaconst{gml{\isacharunderscore}{\kern0pt}nat}\ \isaconst{gzS}\ \isaconst{gzEq}\ \isaconst{gzMem}\ \isaconst{gzAll}\ {\isacharparenleft}{\kern0pt}\isaconst{wftx}\ \isaconst{gzE}{\isacharparenright}{\kern0pt}\ {\isacharparenleft}{\kern0pt}\isaconst{hstepx}\ \isaconst{gzE}{\isacharparenright}{\kern0pt}\ {\isacharparenleft}{\kern0pt}\isaconst{gzf{\isacharunderscore}{\kern0pt}ent}\ \isavar{gp}{\isacharparenright}{\kern0pt}\ \isaconst{gzEmp}\ \isaconst{gzPair}\ \isaconst{gzUni}\ \isaconst{gzPow}\ \isaconst{gzSep}\ \isaconst{gzRep}\ \isaconst{gzOmg}}%
}%
\SNIP{Hybrids-Paper-Statements:thm:gml-pib-gzf-0}{%
\isakeywordONE{thm}\isamarkupfalse%
\ gml{\isacharunderscore}{\kern0pt}pib{\isacharunderscore}{\kern0pt}gzf%
\isanewline%
}%
\SNIP{Hybrids-Paper-Statements:thm:gml-pib-gzf-1}{%
\isa{\isaconst{gml{\isacharunderscore}{\kern0pt}pib}\ \isaconst{gzS}\ \isaconst{gzEq}\ \isaconst{gzMem}\ \isaconst{gzAll}\ {\isacharparenleft}{\kern0pt}\isaconst{wftx}\ \isaconst{gzE}{\isacharparenright}{\kern0pt}\ {\isacharparenleft}{\kern0pt}\isaconst{hstepx}\ \isaconst{gzE}{\isacharparenright}{\kern0pt}\ {\isacharparenleft}{\kern0pt}\isaconst{gzf{\isacharunderscore}{\kern0pt}ent}\ \isavar{gp}{\isacharparenright}{\kern0pt}\ \isaconst{gzEmp}\ \isaconst{gzPair}\ \isaconst{gzUni}\ \isaconst{gzPow}\ \isaconst{gzSep}\ \isaconst{gzRep}}%
}%
\SNIP{Hybrids-Paper-Statements:thm:gml-u-01-ent-0}{%
\isakeywordONE{thm}\isamarkupfalse%
\ gml{\isacharunderscore}{\kern0pt}u{\isacharunderscore}{\kern0pt}{\isadigit{0}}{\isadigit{1}}{\isacharunderscore}{\kern0pt}ent%
\isanewline%
}%
\SNIP{Hybrids-Paper-Statements:thm:gml-u-01-ent-1}{%
\isa{{\isasymlbrakk}\isaconst{PInf}\ {\isasymin}\ \isavar{gp}{\isacharsemicolon}{\kern0pt}\ \isaconst{gml{\isacharunderscore}{\kern0pt}uder}\ {\isacharparenleft}{\kern0pt}\isaconst{gmluJElEq}\ {\isacharbrackleft}{\kern0pt}{\isacharbrackright}{\kern0pt}\ \isaconst{gmluZero}\ {\isacharparenleft}{\kern0pt}\isaconst{gmluSuc}\ \isaconst{gmluZero}{\isacharparenright}{\kern0pt}\ \isaconst{gmluNat}{\isacharparenright}{\kern0pt}{\isasymrbrakk}\ {\isasymLongrightarrow}\ \isaconst{gzf{\isacharunderscore}{\kern0pt}ent}\ \isavar{gp}\ {\isacharbraceleft}{\kern0pt}{\isacharbar}{\kern0pt}\isaconst{gzS}\ \isactrlbold v\isactrlsub {\isadigit{0}}{\isacharcomma}{\kern0pt}\ \isaconst{gml{\isacharunderscore}{\kern0pt}uZ}{\isacharbar}{\kern0pt}{\isacharbraceright}{\kern0pt}\ {\isacharparenleft}{\kern0pt}\isactrlbold {\isadigit{0}}\ \isactrlbold {\isacharequal}{\kern0pt}\ \isactrlbold {\isadigit{1}}{\isacharparenright}{\kern0pt}}%
}%
\SNIP{Hybrids-Paper-Statements:thm:gml-u-fin0-ent-0}{%
\isakeywordONE{thm}\isamarkupfalse%
\ gml{\isacharunderscore}{\kern0pt}u{\isacharunderscore}{\kern0pt}fin{\isadigit{0}}{\isacharunderscore}{\kern0pt}ent%
\isanewline%
}%
\SNIP{Hybrids-Paper-Statements:thm:gml-u-fin0-ent-1}{%
\isa{{\isasymlbrakk}\isaconst{PInf}\ {\isasymin}\ \isavar{gp}{\isacharsemicolon}{\kern0pt}\ \isaconst{gml{\isacharunderscore}{\kern0pt}uder}\ {\isacharparenleft}{\kern0pt}\isaconst{gmluJEl}\ {\isacharbrackleft}{\kern0pt}{\isacharbrackright}{\kern0pt}\ \isavar{c}\ {\isacharparenleft}{\kern0pt}\isaconst{gmluFin}\ {\isadigit{0}}{\isacharparenright}{\kern0pt}{\isacharparenright}{\kern0pt}{\isasymrbrakk}\ {\isasymLongrightarrow}\ \isaconst{gzf{\isacharunderscore}{\kern0pt}ent}\ \isavar{gp}\ {\isacharbraceleft}{\kern0pt}{\isacharbar}{\kern0pt}\isaconst{gzS}\ \isactrlbold v\isactrlsub {\isadigit{0}}{\isacharcomma}{\kern0pt}\ \isaconst{gml{\isacharunderscore}{\kern0pt}uZ}{\isacharbar}{\kern0pt}{\isacharbraceright}{\kern0pt}\ {\isacharparenleft}{\kern0pt}\isactrlbold {\isadigit{0}}\ \isactrlbold {\isacharequal}{\kern0pt}\ \isactrlbold {\isadigit{1}}{\isacharparenright}{\kern0pt}}%
}%
\SNIP{Hybrids-Paper-Statements:thm:gml-u-fin-fin0-ent-0}{%
\isakeywordONE{thm}\isamarkupfalse%
\ gml{\isacharunderscore}{\kern0pt}u{\isacharunderscore}{\kern0pt}fin{\isacharunderscore}{\kern0pt}fin{\isadigit{0}}{\isacharunderscore}{\kern0pt}ent%
\isanewline%
}%
\SNIP{Hybrids-Paper-Statements:thm:gml-u-fin-fin0-ent-1}{%
\isa{\isaconst{gml{\isacharunderscore}{\kern0pt}uder{\isacharunderscore}{\kern0pt}fin}\ {\isacharparenleft}{\kern0pt}\isaconst{gmluJEl}\ {\isacharbrackleft}{\kern0pt}{\isacharbrackright}{\kern0pt}\ \isavar{c}\ {\isacharparenleft}{\kern0pt}\isaconst{gmluFin}\ {\isadigit{0}}{\isacharparenright}{\kern0pt}{\isacharparenright}{\kern0pt}\ {\isasymLongrightarrow}\ \isaconst{gzf{\isacharunderscore}{\kern0pt}ent}\ \isavar{gp}\ {\isacharbraceleft}{\kern0pt}{\isacharbar}{\kern0pt}\isaconst{gzS}\ \isactrlbold v\isactrlsub {\isadigit{0}}{\isacharcomma}{\kern0pt}\ \isaconst{gml{\isacharunderscore}{\kern0pt}uZF}{\isacharbar}{\kern0pt}{\isacharbraceright}{\kern0pt}\ {\isacharparenleft}{\kern0pt}\isactrlbold {\isadigit{0}}\ \isactrlbold {\isacharequal}{\kern0pt}\ \isactrlbold {\isadigit{1}}{\isacharparenright}{\kern0pt}}%
}%
\SNIP{Hybrids-Paper-Statements:thm:gmt-gtg-open-0}{%
\isakeywordONE{thm}\isamarkupfalse%
\ gmt{\isacharunderscore}{\kern0pt}gtg{\isacharunderscore}{\kern0pt}open%
\isanewline%
}%
\SNIP{Hybrids-Paper-Statements:thm:gmt-gtg-open-1}{%
\isa{{\isasymlbrakk}\isaconst{PInf}\ {\isasymin}\ \isavar{gp}{\isacharsemicolon}{\kern0pt}\ {\isasymAnd}\isabound{{\isasymDelta}}\ \isabound{U}{\isachardot}{\kern0pt}\ \isaconst{gmt{\isacharunderscore}{\kern0pt}otow}\ \isaconst{gzS}\ \isaconst{gzEq}\ \isaconst{gzMem}\ \isaconst{gzAll}\ {\isacharparenleft}{\kern0pt}\isaconst{wftx}\ \isaconst{gzE}{\isacharparenright}{\kern0pt}\ {\isacharparenleft}{\kern0pt}\isaconst{hstepx}\ \isaconst{gzE}{\isacharparenright}{\kern0pt}\ {\isacharparenleft}{\kern0pt}\isaconst{gtg{\isacharunderscore}{\kern0pt}ent}\ \isavar{gp}\ {\isacharparenleft}{\kern0pt}\isaconst{TwN}\ \isavar{n}{\isacharparenright}{\kern0pt}{\isacharparenright}{\kern0pt}\ \isaconst{gzEmp}\ \isaconst{gzPair}\ \isaconst{gzUni}\ \isaconst{gzPow}\ \isaconst{gzSep}\ \isaconst{gzRep}\ \isaconst{gzOmg}\ \isavar{n}\ \isabound{U}\ \isabound{{\isasymDelta}}\ {\isasymLongrightarrow}\ \isaconst{gtg{\isacharunderscore}{\kern0pt}ent}\ \isavar{gp}\ {\isacharparenleft}{\kern0pt}\isaconst{TwN}\ \isavar{n}{\isacharparenright}{\kern0pt}\ \isabound{{\isasymDelta}}\ \isavar{G}{\isasymrbrakk}\ {\isasymLongrightarrow}\ \isaconst{gtg{\isacharunderscore}{\kern0pt}ent}\ \isavar{gp}\ {\isacharparenleft}{\kern0pt}\isaconst{TwN}\ \isavar{n}{\isacharparenright}{\kern0pt}\ {\isacharbraceleft}{\kern0pt}{\isacharbar}{\kern0pt}{\isacharbar}{\kern0pt}{\isacharbraceright}{\kern0pt}\ \isavar{G}}%
}%
\SNIP{Hybrids-Paper-Statements:thm:gmt-gtg-self-fin-0}{%
\isakeywordONE{thm}\isamarkupfalse%
\ gmt{\isacharunderscore}{\kern0pt}gtg{\isacharunderscore}{\kern0pt}self{\isacharunderscore}{\kern0pt}fin%
\isanewline%
}%
\SNIP{Hybrids-Paper-Statements:thm:gmt-gtg-self-fin-1}{%
\isa{\isaconst{gmt{\isacharunderscore}{\kern0pt}der{\isacharunderscore}{\kern0pt}fin}\ {\isacharparenleft}{\kern0pt}\isaconst{enat}\ \isavar{n}{\isacharparenright}{\kern0pt}\ {\isacharparenleft}{\kern0pt}\isaconst{gmtJEl}\ {\isacharbrackleft}{\kern0pt}{\isacharbrackright}{\kern0pt}\ {\isacharparenleft}{\kern0pt}\isaconst{gmtCU}\ \isavar{l}{\isacharparenright}{\kern0pt}\ {\isacharparenleft}{\kern0pt}\isaconst{gmtU}\ \isavar{l}{\isacharparenright}{\kern0pt}{\isacharparenright}{\kern0pt}\ {\isasymLongrightarrow}\ \isaconst{gtg{\isacharunderscore}{\kern0pt}ent}\ {\isacharbraceleft}{\kern0pt}{\isacharbraceright}{\kern0pt}\ {\isacharparenleft}{\kern0pt}\isaconst{TwN}\ \isavar{n}{\isacharparenright}{\kern0pt}\ {\isacharbraceleft}{\kern0pt}{\isacharbar}{\kern0pt}{\isacharbar}{\kern0pt}{\isacharbraceright}{\kern0pt}\ {\isacharparenleft}{\kern0pt}\isaconst{gset{\isacharunderscore}{\kern0pt}ops{\isachardot}{\kern0pt}sEx}\ \isaconst{gzAll}\ {\isacharparenleft}{\kern0pt}\isactrlbold {\isasymlambda}\isaconst{gzMem}\ \isactrlbold v\isactrlsub {\isadigit{0}}\ \isactrlbold v\isactrlsub {\isadigit{0}}{\isacharparenright}{\kern0pt}{\isacharparenright}{\kern0pt}}%
}%
\SNIP{Hybrids-Paper-Statements:thm:gpg-inf-ne0-neq-gzf-inf-0}{%
\isakeywordONE{thm}\isamarkupfalse%
\ gpg{\isacharunderscore}{\kern0pt}inf{\isacharunderscore}{\kern0pt}ne{\isadigit{0}}{\isacharunderscore}{\kern0pt}neq{\isacharunderscore}{\kern0pt}gzf{\isacharunderscore}{\kern0pt}inf%
\isanewline%
}%
\SNIP{Hybrids-Paper-Statements:thm:gpg-inf-ne0-neq-gzf-inf-1}{%
\isa{\isaconst{wfcW}\ {\isacharparenleft}{\kern0pt}\isaconst{wftx}\ \isaconst{gzE}{\isacharparenright}{\kern0pt}\ \isavar{{\isasymDelta}}\ {\isasymLongrightarrow}\ \isaconst{gzf{\isacharunderscore}{\kern0pt}ent}\ {\isacharbraceleft}{\kern0pt}\isaconst{PInf}{\isacharbraceright}{\kern0pt}\ \isavar{{\isasymDelta}}\ {\isacharparenleft}{\kern0pt}\isaconst{gzEq}\ {\isacharparenleft}{\kern0pt}\isaconst{gzSep}\ {\isacharparenleft}{\kern0pt}\isaconst{gml{\isacharunderscore}{\kern0pt}nat{\isachardot}{\kern0pt}gml{\isacharunderscore}{\kern0pt}N}\ \isaconst{gzMem}\ \isaconst{gzAll}\ \isaconst{gzEmp}\ \isaconst{gzPair}\ \isaconst{gzUni}\ \isaconst{gzPow}\ \isaconst{gzSep}\ \isaconst{gzOmg}{\isacharparenright}{\kern0pt}\ {\isacharparenleft}{\kern0pt}\isactrlbold {\isasymlambda}{\isacharparenleft}{\kern0pt}\isactrlbold {\isasymnot}\isaconst{gzEq}\ \isactrlbold v\isactrlsub {\isadigit{0}}\ \isaconst{gzEmp}{\isacharparenright}{\kern0pt}{\isacharparenright}{\kern0pt}{\isacharparenright}{\kern0pt}\ {\isacharparenleft}{\kern0pt}\isaconst{gml{\isacharunderscore}{\kern0pt}nat{\isachardot}{\kern0pt}gml{\isacharunderscore}{\kern0pt}N}\ \isaconst{gzMem}\ \isaconst{gzAll}\ \isaconst{gzEmp}\ \isaconst{gzPair}\ \isaconst{gzUni}\ \isaconst{gzPow}\ \isaconst{gzSep}\ \isaconst{gzOmg}{\isacharparenright}{\kern0pt}\ \isactrlbold B{\isacharparenright}{\kern0pt}\isasep\isanewline%
}%
\SNIP{Hybrids-Paper-Statements:thm:gpg-inf-ne0-neq-gzf-inf-2}{%
\isaconst{wfcW}\ {\isacharparenleft}{\kern0pt}\isaconst{wftx}\ \isaconst{gzE}{\isacharparenright}{\kern0pt}\ \isavar{{\isasymDelta}}\ {\isasymLongrightarrow}\ \isaconst{gzf{\isacharunderscore}{\kern0pt}ent}\ {\isacharbraceleft}{\kern0pt}\isaconst{PInf}{\isacharbraceright}{\kern0pt}\ \isavar{{\isasymDelta}}\ {\isacharparenleft}{\kern0pt}\isactrlbold {\isasymnot}\isaconst{gzEq}\ {\isacharparenleft}{\kern0pt}\isaconst{gzSep}\ {\isacharparenleft}{\kern0pt}\isaconst{gml{\isacharunderscore}{\kern0pt}nat{\isachardot}{\kern0pt}gml{\isacharunderscore}{\kern0pt}N}\ \isaconst{gzMem}\ \isaconst{gzAll}\ \isaconst{gzEmp}\ \isaconst{gzPair}\ \isaconst{gzUni}\ \isaconst{gzPow}\ \isaconst{gzSep}\ \isaconst{gzOmg}{\isacharparenright}{\kern0pt}\ {\isacharparenleft}{\kern0pt}\isactrlbold {\isasymlambda}{\isacharparenleft}{\kern0pt}\isactrlbold {\isasymnot}\isaconst{gzEq}\ \isactrlbold v\isactrlsub {\isadigit{0}}\ \isaconst{gzEmp}{\isacharparenright}{\kern0pt}{\isacharparenright}{\kern0pt}{\isacharparenright}{\kern0pt}\ {\isacharparenleft}{\kern0pt}\isaconst{gml{\isacharunderscore}{\kern0pt}nat{\isachardot}{\kern0pt}gml{\isacharunderscore}{\kern0pt}N}\ \isaconst{gzMem}\ \isaconst{gzAll}\ \isaconst{gzEmp}\ \isaconst{gzPair}\ \isaconst{gzUni}\ \isaconst{gzPow}\ \isaconst{gzSep}\ \isaconst{gzOmg}{\isacharparenright}{\kern0pt}{\isacharparenright}{\kern0pt}}%
}%
\SNIP{Hybrids-Paper-Statements:thm:gpg-inf-refl-eq-gzf-inf-0}{%
\isakeywordONE{thm}\isamarkupfalse%
\ gpg{\isacharunderscore}{\kern0pt}inf{\isacharunderscore}{\kern0pt}refl{\isacharunderscore}{\kern0pt}eq{\isacharunderscore}{\kern0pt}gzf{\isacharunderscore}{\kern0pt}inf%
\isanewline%
}%
\SNIP{Hybrids-Paper-Statements:thm:gpg-inf-refl-eq-gzf-inf-1}{%
\isa{\isaconst{wfcW}\ {\isacharparenleft}{\kern0pt}\isaconst{wftx}\ \isaconst{gzE}{\isacharparenright}{\kern0pt}\ \isavar{{\isasymDelta}}\ {\isasymLongrightarrow}\ \isaconst{gzf{\isacharunderscore}{\kern0pt}ent}\ {\isacharbraceleft}{\kern0pt}\isaconst{PInf}{\isacharbraceright}{\kern0pt}\ \isavar{{\isasymDelta}}\ {\isacharparenleft}{\kern0pt}\isaconst{gzEq}\ {\isacharparenleft}{\kern0pt}\isaconst{gzSep}\ {\isacharparenleft}{\kern0pt}\isaconst{gml{\isacharunderscore}{\kern0pt}nat{\isachardot}{\kern0pt}gml{\isacharunderscore}{\kern0pt}N}\ \isaconst{gzMem}\ \isaconst{gzAll}\ \isaconst{gzEmp}\ \isaconst{gzPair}\ \isaconst{gzUni}\ \isaconst{gzPow}\ \isaconst{gzSep}\ \isaconst{gzOmg}{\isacharparenright}{\kern0pt}\ {\isacharparenleft}{\kern0pt}\isactrlbold {\isasymlambda}\isaconst{gzEq}\ \isactrlbold v\isactrlsub {\isadigit{0}}\ \isactrlbold v\isactrlsub {\isadigit{0}}{\isacharparenright}{\kern0pt}{\isacharparenright}{\kern0pt}\ {\isacharparenleft}{\kern0pt}\isaconst{gml{\isacharunderscore}{\kern0pt}nat{\isachardot}{\kern0pt}gml{\isacharunderscore}{\kern0pt}N}\ \isaconst{gzMem}\ \isaconst{gzAll}\ \isaconst{gzEmp}\ \isaconst{gzPair}\ \isaconst{gzUni}\ \isaconst{gzPow}\ \isaconst{gzSep}\ \isaconst{gzOmg}{\isacharparenright}{\kern0pt}\ \isactrlbold B{\isacharparenright}{\kern0pt}\isasep\isanewline%
}%
\SNIP{Hybrids-Paper-Statements:thm:gpg-inf-refl-eq-gzf-inf-2}{%
\isaconst{wfcW}\ {\isacharparenleft}{\kern0pt}\isaconst{wftx}\ \isaconst{gzE}{\isacharparenright}{\kern0pt}\ \isavar{{\isasymDelta}}\ {\isasymLongrightarrow}\ \isaconst{gzf{\isacharunderscore}{\kern0pt}ent}\ {\isacharbraceleft}{\kern0pt}\isaconst{PInf}{\isacharbraceright}{\kern0pt}\ \isavar{{\isasymDelta}}\ {\isacharparenleft}{\kern0pt}\isaconst{gzEq}\ {\isacharparenleft}{\kern0pt}\isaconst{gzSep}\ {\isacharparenleft}{\kern0pt}\isaconst{gml{\isacharunderscore}{\kern0pt}nat{\isachardot}{\kern0pt}gml{\isacharunderscore}{\kern0pt}N}\ \isaconst{gzMem}\ \isaconst{gzAll}\ \isaconst{gzEmp}\ \isaconst{gzPair}\ \isaconst{gzUni}\ \isaconst{gzPow}\ \isaconst{gzSep}\ \isaconst{gzOmg}{\isacharparenright}{\kern0pt}\ {\isacharparenleft}{\kern0pt}\isactrlbold {\isasymlambda}\isaconst{gzEq}\ \isactrlbold v\isactrlsub {\isadigit{0}}\ \isactrlbold v\isactrlsub {\isadigit{0}}{\isacharparenright}{\kern0pt}{\isacharparenright}{\kern0pt}\ {\isacharparenleft}{\kern0pt}\isaconst{gml{\isacharunderscore}{\kern0pt}nat{\isachardot}{\kern0pt}gml{\isacharunderscore}{\kern0pt}N}\ \isaconst{gzMem}\ \isaconst{gzAll}\ \isaconst{gzEmp}\ \isaconst{gzPair}\ \isaconst{gzUni}\ \isaconst{gzPow}\ \isaconst{gzSep}\ \isaconst{gzOmg}{\isacharparenright}{\kern0pt}{\isacharparenright}{\kern0pt}}%
}%
\SNIP{Hybrids-Paper-Statements:thm:gtg-U-sub-0}{%
\isakeywordONE{thm}\isamarkupfalse%
\ gtg{\isacharunderscore}{\kern0pt}U{\isacharunderscore}{\kern0pt}sub%
\isanewline%
}%
\SNIP{Hybrids-Paper-Statements:thm:gtg-U-sub-1}{%
\isa{{\isasymlbrakk}\isaconst{gtg{\isacharunderscore}{\kern0pt}zv}\ {\isacharparenleft}{\kern0pt}{\isasymlambda}{\isacharunderscore}{\kern0pt}{\isachardot}{\kern0pt}\ \isaconst{True}{\isacharparenright}{\kern0pt}\ \isavar{m}\ \isavar{{\isasymeta}}\ \isaconst{gtg{\isacharunderscore}{\kern0pt}cUniv{\isadigit{0}}}{\isacharsemicolon}{\kern0pt}\ \isavar{m}\ \isavar{A}\ {\isacharparenleft}{\kern0pt}\isavar{{\isasymeta}}\ {\isadigit{0}}{\isacharparenright}{\kern0pt}{\isacharsemicolon}{\kern0pt}\ {\isasymAnd}\isabound{z}{\isachardot}{\kern0pt}\ \isavar{m}\ \isabound{z}\ \isavar{S}\ {\isasymLongrightarrow}\ \isavar{m}\ \isabound{z}\ \isavar{A}{\isasymrbrakk}\ {\isasymLongrightarrow}\ \isavar{m}\ \isavar{S}\ {\isacharparenleft}{\kern0pt}\isavar{{\isasymeta}}\ {\isadigit{0}}{\isacharparenright}{\kern0pt}}%
}%
\SNIP{Hybrids-Paper-Statements:thm:gtg-W-Az-0}{%
\isakeywordONE{thm}\isamarkupfalse%
\ gtg{\isacharunderscore}{\kern0pt}W{\isacharunderscore}{\kern0pt}Az%
\isanewline%
}%
\SNIP{Hybrids-Paper-Statements:thm:gtg-W-Az-1}{%
\isa{\isaconst{wftx}\ \isaconst{gzE}\ {\isacharparenleft}{\kern0pt}\isaconst{gset{\isacharunderscore}{\kern0pt}ops{\isachardot}{\kern0pt}gtg{\isacharunderscore}{\kern0pt}A}\ \isaconst{gzEq}\ \isaconst{gzMem}\ \isaconst{gzAll}{\isacharparenright}{\kern0pt}}%
}%
\SNIP{Hybrids-Paper-Statements:thm:gtg-W-Tz-0}{%
\isakeywordONE{thm}\isamarkupfalse%
\ gtg{\isacharunderscore}{\kern0pt}W{\isacharunderscore}{\kern0pt}Tz%
\isanewline%
}%
\SNIP{Hybrids-Paper-Statements:thm:gtg-W-Tz-1}{%
\isa{\isaconst{wftx}\ \isaconst{gzE}\ {\isacharparenleft}{\kern0pt}\isaconst{gset{\isacharunderscore}{\kern0pt}ops{\isachardot}{\kern0pt}gtg{\isacharunderscore}{\kern0pt}T}\ \isaconst{gzEq}\ \isaconst{gzMem}\ \isaconst{gzAll}\ \isavar{k}{\isacharparenright}{\kern0pt}}%
}%
\SNIP{Hybrids-Paper-Statements:thm:gtg-ax-lower-0}{%
\isakeywordONE{thm}\isamarkupfalse%
\ gtg{\isacharunderscore}{\kern0pt}ax{\isacharunderscore}{\kern0pt}lower%
\isanewline%
}%
\SNIP{Hybrids-Paper-Statements:thm:gtg-ax-lower-1}{%
\isa{{\isasymlbrakk}\isaconst{gtg{\isacharunderscore}{\kern0pt}le}\ \isavar{lv}\ \isavar{lv{\isacharprime}{\kern0pt}}{\isacharsemicolon}{\kern0pt}\ \isavar{a}\ {\isacharbar}{\kern0pt}{\isasymin}{\isacharbar}{\kern0pt}\ \isaconst{gtg{\isacharunderscore}{\kern0pt}ax}\ \isavar{lv}{\isasymrbrakk}\ {\isasymLongrightarrow}\ \isaconst{gzf{\isacharunderscore}{\kern0pt}ent}\ \isavar{gp}\ {\isacharparenleft}{\kern0pt}\isaconst{gtg{\isacharunderscore}{\kern0pt}ax}\ \isavar{lv{\isacharprime}{\kern0pt}}\ {\isacharbar}{\kern0pt}{\isasymunion}{\isacharbar}{\kern0pt}\ \isavar{{\isasymGamma}}{\isacharparenright}{\kern0pt}\ \isavar{a}}%
}%
\SNIP{Hybrids-Paper-Statements:thm:gtg-cl-ax-0}{%
\isakeywordONE{thm}\isamarkupfalse%
\ gtg{\isacharunderscore}{\kern0pt}cl{\isacharunderscore}{\kern0pt}ax%
\isanewline%
}%
\SNIP{Hybrids-Paper-Statements:thm:gtg-cl-ax-1}{%
\isa{\isaconst{gtg{\isacharunderscore}{\kern0pt}cl}\ {\isacharparenleft}{\kern0pt}\isaconst{wftx}\ \isaconst{gzE}{\isacharparenright}{\kern0pt}\ {\isacharparenleft}{\kern0pt}\isaconst{gtg{\isacharunderscore}{\kern0pt}ax}\ \isavar{lv}{\isacharparenright}{\kern0pt}}%
}%
\SNIP{Hybrids-Paper-Statements:thm:gtg-closed-Az-0}{%
\isakeywordONE{thm}\isamarkupfalse%
\ gtg{\isacharunderscore}{\kern0pt}closed{\isacharunderscore}{\kern0pt}Az%
\isanewline%
}%
\SNIP{Hybrids-Paper-Statements:thm:gtg-closed-Az-1}{%
\isa{\isaconst{Syntax{\isacharunderscore}{\kern0pt}Term{\isachardot}{\kern0pt}closed}\ {\isacharparenleft}{\kern0pt}\isaconst{gset{\isacharunderscore}{\kern0pt}ops{\isachardot}{\kern0pt}gtg{\isacharunderscore}{\kern0pt}A}\ \isaconst{gzEq}\ \isaconst{gzMem}\ \isaconst{gzAll}{\isacharparenright}{\kern0pt}}%
}%
\SNIP{Hybrids-Paper-Statements:thm:gtg-closed-Tz-0}{%
\isakeywordONE{thm}\isamarkupfalse%
\ gtg{\isacharunderscore}{\kern0pt}closed{\isacharunderscore}{\kern0pt}Tz%
\isanewline%
}%
\SNIP{Hybrids-Paper-Statements:thm:gtg-closed-Tz-1}{%
\isa{\isaconst{Syntax{\isacharunderscore}{\kern0pt}Term{\isachardot}{\kern0pt}closed}\ {\isacharparenleft}{\kern0pt}\isaconst{gset{\isacharunderscore}{\kern0pt}ops{\isachardot}{\kern0pt}gtg{\isacharunderscore}{\kern0pt}T}\ \isaconst{gzEq}\ \isaconst{gzMem}\ \isaconst{gzAll}\ \isavar{k}{\isacharparenright}{\kern0pt}}%
}%
\SNIP{Hybrids-Paper-Statements:thm:gtg-closed-cT-0}{%
\isakeywordONE{thm}\isamarkupfalse%
\ gtg{\isacharunderscore}{\kern0pt}closed{\isacharunderscore}{\kern0pt}cT%
\isanewline%
}%
\SNIP{Hybrids-Paper-Statements:thm:gtg-closed-cT-1}{%
\isa{\isaconst{Syntax{\isacharunderscore}{\kern0pt}Term{\isachardot}{\kern0pt}closed}\ {\isacharparenleft}{\kern0pt}\isaconst{gtg{\isacharunderscore}{\kern0pt}cT}\ \isavar{k}{\isacharparenright}{\kern0pt}}%
}%
\SNIP{Hybrids-Paper-Statements:thm:gtg-consistent-N-fin-0}{%
\isakeywordONE{thm}\isamarkupfalse%
\ gtg{\isacharunderscore}{\kern0pt}consistent{\isacharunderscore}{\kern0pt}N{\isacharunderscore}{\kern0pt}fin%
\isanewline%
}%
\SNIP{Hybrids-Paper-Statements:thm:gtg-consistent-N-fin-1}{%
\isa{{\isasymlbrakk}\isaconst{gtg{\isacharunderscore}{\kern0pt}modelN{\isacharunderscore}{\kern0pt}core}\ \isavar{mem}\ \isavar{memp}\ \isavar{mpair}\ \isavar{muni}\ \isavar{mpow}\ \isavar{mrep}\ \isavar{msep}\ \isavar{momg}\ \isavar{mch}\ \isavar{gzh}\ \isavar{gzv}\ \isavar{n}{\isacharsemicolon}{\kern0pt}\ \isaconst{PInf}\ {\isasymnotin}\ \isavar{gp}{\isasymrbrakk}\ {\isasymLongrightarrow}\ {\isasymnot}\ \isaconst{gtg{\isacharunderscore}{\kern0pt}ent}\ \isavar{gp}\ {\isacharparenleft}{\kern0pt}\isaconst{TwN}\ \isavar{n}{\isacharparenright}{\kern0pt}\ {\isacharbraceleft}{\kern0pt}{\isacharbar}{\kern0pt}{\isacharbar}{\kern0pt}{\isacharbraceright}{\kern0pt}\ {\isacharparenleft}{\kern0pt}\isactrlbold {\isadigit{0}}\ \isactrlbold {\isacharequal}{\kern0pt}\ \isactrlbold {\isadigit{1}}{\isacharparenright}{\kern0pt}}%
}%
\SNIP{Hybrids-Paper-Statements:thm:gtg-cz-zfa-0}{%
\isakeywordONE{thm}\isamarkupfalse%
\ gtg{\isacharunderscore}{\kern0pt}cz{\isacharunderscore}{\kern0pt}zfa%
\isanewline%
}%
\SNIP{Hybrids-Paper-Statements:thm:gtg-cz-zfa-1}{%
\isa{{\isasymlbrakk}\isaconst{PNind}\ {\isasymin}\ \isavar{gp}{\isacharsemicolon}{\kern0pt}\ \isaconst{PSati}\ {\isasymin}\ \isavar{gp}{\isasymrbrakk}\ {\isasymLongrightarrow}\ \isaconst{cz{\isacharunderscore}{\kern0pt}zfa}\ \isaconst{gzS}\ \isaconst{gzEq}\ \isaconst{gzMem}\ \isaconst{gzAll}\ {\isacharparenleft}{\kern0pt}\isaconst{wftx}\ \isaconst{gzE}{\isacharparenright}{\kern0pt}\ {\isacharparenleft}{\kern0pt}\isaconst{hstepx}\ \isaconst{gzE}{\isacharparenright}{\kern0pt}\ {\isacharparenleft}{\kern0pt}\isaconst{gtg{\isacharunderscore}{\kern0pt}ent}\ \isavar{gp}\ \isavar{lv}{\isacharparenright}{\kern0pt}\ \isaconst{gzPair}\ \isaconst{gzUni}\ \isaconst{gzSep}\ \isaconst{gzEmp}\ \isaconst{gzRep}\ \isaconst{gzPow}\ \isaconst{gzCh}}%
}%
\SNIP{Hybrids-Paper-Statements:thm:gtg-ent-T-0}{%
\isakeywordONE{thm}\isamarkupfalse%
\ gtg{\isacharunderscore}{\kern0pt}ent{\isacharunderscore}{\kern0pt}T%
\isanewline%
}%
\SNIP{Hybrids-Paper-Statements:thm:gtg-ent-T-1}{%
\isa{\isaconst{gtg{\isacharunderscore}{\kern0pt}ent}\ \isavar{gp}\ {\isacharparenleft}{\kern0pt}\isaconst{TwN}\ {\isacharparenleft}{\kern0pt}\isaconst{Suc}\ \isavar{n}{\isacharparenright}{\kern0pt}{\isacharparenright}{\kern0pt}\ \isavar{{\isasymGamma}}\ {\isacharparenleft}{\kern0pt}\isaconst{gset{\isacharunderscore}{\kern0pt}ops{\isachardot}{\kern0pt}gtg{\isacharunderscore}{\kern0pt}T}\ \isaconst{gzEq}\ \isaconst{gzMem}\ \isaconst{gzAll}\ \isavar{n}{\isacharparenright}{\kern0pt}}%
}%
\SNIP{Hybrids-Paper-Statements:thm:gtg-ent-tow-E-0}{%
\isakeywordONE{thm}\isamarkupfalse%
\ gtg{\isacharunderscore}{\kern0pt}ent{\isacharunderscore}{\kern0pt}tow{\isacharunderscore}{\kern0pt}E%
\isanewline%
}%
\SNIP{Hybrids-Paper-Statements:thm:gtg-ent-tow-E-1}{%
\isa{{\isasymlbrakk}\isaconst{wfcW}\ {\isacharparenleft}{\kern0pt}\isaconst{wftx}\ \isaconst{gzE}{\isacharparenright}{\kern0pt}\ \isavar{{\isasymGamma}}{\isacharsemicolon}{\kern0pt}\ {\isasymAnd}\isabound{{\isasymDelta}}\ \isabound{U}{\isachardot}{\kern0pt}\ {\isasymlbrakk}\isaconst{wfcW}\ {\isacharparenleft}{\kern0pt}\isaconst{wftx}\ \isaconst{gzE}{\isacharparenright}{\kern0pt}\ \isabound{{\isasymDelta}}{\isacharsemicolon}{\kern0pt}\ {\isasymAnd}\isabound{{\isasymphi}}{\isachardot}{\kern0pt}\ \isaconst{gtg{\isacharunderscore}{\kern0pt}ent}\ \isavar{gp}\ {\isacharparenleft}{\kern0pt}\isaconst{TwN}\ {\isacharparenleft}{\kern0pt}\isaconst{Suc}\ \isavar{n}{\isacharparenright}{\kern0pt}{\isacharparenright}{\kern0pt}\ \isavar{{\isasymGamma}}\ \isabound{{\isasymphi}}\ {\isasymLongrightarrow}\ \isaconst{gtg{\isacharunderscore}{\kern0pt}ent}\ \isavar{gp}\ {\isacharparenleft}{\kern0pt}\isaconst{TwN}\ {\isacharparenleft}{\kern0pt}\isaconst{Suc}\ \isavar{n}{\isacharparenright}{\kern0pt}{\isacharparenright}{\kern0pt}\ \isabound{{\isasymDelta}}\ \isabound{{\isasymphi}}{\isacharsemicolon}{\kern0pt}\ {\isasymforall}\isabound{i}{\isasymle}\isavar{n}{\isachardot}{\kern0pt}\ \isaconst{gtg{\isacharunderscore}{\kern0pt}ent}\ \isavar{gp}\ {\isacharparenleft}{\kern0pt}\isaconst{TwN}\ {\isacharparenleft}{\kern0pt}\isaconst{Suc}\ \isavar{n}{\isacharparenright}{\kern0pt}{\isacharparenright}{\kern0pt}\ \isabound{{\isasymDelta}}\ {\isacharparenleft}{\kern0pt}\isaconst{gzS}\ {\isacharparenleft}{\kern0pt}\isabound{U}\ \isabound{i}{\isacharparenright}{\kern0pt}{\isacharparenright}{\kern0pt}{\isacharsemicolon}{\kern0pt}\ {\isasymforall}\isabound{i}{\isasymle}\isavar{n}{\isachardot}{\kern0pt}\ \isaconst{gtg{\isacharunderscore}{\kern0pt}ent}\ \isavar{gp}\ {\isacharparenleft}{\kern0pt}\isaconst{TwN}\ {\isacharparenleft}{\kern0pt}\isaconst{Suc}\ \isavar{n}{\isacharparenright}{\kern0pt}{\isacharparenright}{\kern0pt}\ \isabound{{\isasymDelta}}\ {\isacharparenleft}{\kern0pt}\isaconst{gset{\isacharunderscore}{\kern0pt}ops{\isachardot}{\kern0pt}gml{\isacharunderscore}{\kern0pt}Univ{\isadigit{0}}}\ \isaconst{gzEq}\ \isaconst{gzMem}\ \isaconst{gzAll}\ {\isacharparenleft}{\kern0pt}\isabound{U}\ \isabound{i}{\isacharparenright}{\kern0pt}{\isacharparenright}{\kern0pt}{\isacharsemicolon}{\kern0pt}\ {\isasymforall}\isabound{i}{\isacharless}{\kern0pt}\isavar{n}{\isachardot}{\kern0pt}\ \isaconst{gtg{\isacharunderscore}{\kern0pt}ent}\ \isavar{gp}\ {\isacharparenleft}{\kern0pt}\isaconst{TwN}\ {\isacharparenleft}{\kern0pt}\isaconst{Suc}\ \isavar{n}{\isacharparenright}{\kern0pt}{\isacharparenright}{\kern0pt}\ \isabound{{\isasymDelta}}\ {\isacharparenleft}{\kern0pt}\isaconst{gzMem}\ {\isacharparenleft}{\kern0pt}\isabound{U}\ \isabound{i}{\isacharparenright}{\kern0pt}\ {\isacharparenleft}{\kern0pt}\isabound{U}\ {\isacharparenleft}{\kern0pt}\isaconst{Suc}\ \isabound{i}{\isacharparenright}{\kern0pt}{\isacharparenright}{\kern0pt}{\isacharparenright}{\kern0pt}{\isasymrbrakk}\ {\isasymLongrightarrow}\ \isaconst{gtg{\isacharunderscore}{\kern0pt}ent}\ \isavar{gp}\ {\isacharparenleft}{\kern0pt}\isaconst{TwN}\ {\isacharparenleft}{\kern0pt}\isaconst{Suc}\ \isavar{n}{\isacharparenright}{\kern0pt}{\isacharparenright}{\kern0pt}\ \isabound{{\isasymDelta}}\ \isavar{G}{\isasymrbrakk}\ {\isasymLongrightarrow}\ \isaconst{gtg{\isacharunderscore}{\kern0pt}ent}\ \isavar{gp}\ {\isacharparenleft}{\kern0pt}\isaconst{TwN}\ {\isacharparenleft}{\kern0pt}\isaconst{Suc}\ \isavar{n}{\isacharparenright}{\kern0pt}{\isacharparenright}{\kern0pt}\ \isavar{{\isasymGamma}}\ \isavar{G}}%
}%
\SNIP{Hybrids-Paper-Statements:thm:gtg-ent-zf-inf-0}{%
\isakeywordONE{thm}\isamarkupfalse%
\ gtg{\isacharunderscore}{\kern0pt}ent{\isacharunderscore}{\kern0pt}zf{\isacharunderscore}{\kern0pt}inf%
\isanewline%
}%
\SNIP{Hybrids-Paper-Statements:thm:gtg-ent-zf-inf-1}{%
\isa{{\isasymlbrakk}\isavar{lv}\ {\isasymnoteq}\ \isaconst{TwN}\ {\isadigit{0}}{\isacharsemicolon}{\kern0pt}\ \isaconst{wfcW}\ {\isacharparenleft}{\kern0pt}\isaconst{wftx}\ \isaconst{gzE}{\isacharparenright}{\kern0pt}\ \isavar{{\isasymGamma}}{\isasymrbrakk}\ {\isasymLongrightarrow}\ \isaconst{gtg{\isacharunderscore}{\kern0pt}ent}\ \isavar{gp}\ \isavar{lv}\ \isavar{{\isasymGamma}}\ {\isacharparenleft}{\kern0pt}\isaconst{gset{\isacharunderscore}{\kern0pt}ops{\isachardot}{\kern0pt}gz{\isacharunderscore}{\kern0pt}tr}\ \isaconst{gzEq}\ \isaconst{gzMem}\ \isaconst{gzAll}\ {\isacharparenleft}{\kern0pt}\isaconst{zf{\isacharunderscore}{\kern0pt}syntax{\isachardot}{\kern0pt}zf{\isacharunderscore}{\kern0pt}inf}\ {\isasymlbrace}\isaconst{roNot}{\isasymrbrace}\ {\isasymlbrace}\isaconst{roOr}{\isasymrbrace}\ {\isasymlbrace}\isaconst{roEq}{\isasymrbrace}\ {\isadigit{1}}{\isadigit{0}}\ {\isadigit{1}}{\isadigit{1}}{\isacharparenright}{\kern0pt}{\isacharparenright}{\kern0pt}}%
}%
\SNIP{Hybrids-Paper-Statements:thm:gtg-found-0}{%
\isakeywordONE{thm}\isamarkupfalse%
\ gtg{\isacharunderscore}{\kern0pt}found%
\isanewline%
}%
\SNIP{Hybrids-Paper-Statements:thm:gtg-found-1}{%
\isa{\isaconst{PFound}\ {\isasymin}\ \isavar{gp}\ {\isasymLongrightarrow}\ \isaconst{gsetW{\isacharunderscore}{\kern0pt}found}\ \isaconst{gzS}\ \isaconst{gzEq}\ \isaconst{gzMem}\ \isaconst{gzAll}\ {\isacharparenleft}{\kern0pt}\isaconst{wftx}\ \isaconst{gzE}{\isacharparenright}{\kern0pt}\ {\isacharparenleft}{\kern0pt}\isaconst{hstepx}\ \isaconst{gzE}{\isacharparenright}{\kern0pt}\ {\isacharparenleft}{\kern0pt}\isaconst{gtg{\isacharunderscore}{\kern0pt}ent}\ \isavar{gp}\ \isavar{lv}{\isacharparenright}{\kern0pt}}%
}%
\SNIP{Hybrids-Paper-Statements:thm:gtg-gcalc-sig-0}{%
\isakeywordONE{thm}\isamarkupfalse%
\ gtg{\isacharunderscore}{\kern0pt}gcalc{\isacharunderscore}{\kern0pt}sig%
\isanewline%
}%
\SNIP{Hybrids-Paper-Statements:thm:gtg-gcalc-sig-1}{%
\isa{\isaconst{gcalc{\isacharunderscore}{\kern0pt}sig}\ {\isacharparenleft}{\kern0pt}\isaconst{wftx}\ \isaconst{gzE}{\isacharparenright}{\kern0pt}\ {\isacharparenleft}{\kern0pt}\isaconst{hstepx}\ \isaconst{gzE}{\isacharparenright}{\kern0pt}\ {\isacharparenleft}{\kern0pt}\isaconst{gtg{\isacharunderscore}{\kern0pt}ent}\ \isavar{gp}\ \isavar{lv}{\isacharparenright}{\kern0pt}}%
}%
\SNIP{Hybrids-Paper-Statements:thm:gtg-gsetW-0}{%
\isakeywordONE{thm}\isamarkupfalse%
\ gtg{\isacharunderscore}{\kern0pt}gsetW%
\isanewline%
}%
\SNIP{Hybrids-Paper-Statements:thm:gtg-gsetW-1}{%
\isa{\isaconst{gsetW}\ \isaconst{gzS}\ \isaconst{gzEq}\ \isaconst{gzMem}\ \isaconst{gzAll}\ {\isacharparenleft}{\kern0pt}\isaconst{wftx}\ \isaconst{gzE}{\isacharparenright}{\kern0pt}\ {\isacharparenleft}{\kern0pt}\isaconst{hstepx}\ \isaconst{gzE}{\isacharparenright}{\kern0pt}\ {\isacharparenleft}{\kern0pt}\isaconst{gtg{\isacharunderscore}{\kern0pt}ent}\ \isavar{gp}\ \isavar{lv}{\isacharparenright}{\kern0pt}}%
}%
\SNIP{Hybrids-Paper-Statements:thm:gtg-gzfW-0}{%
\isakeywordONE{thm}\isamarkupfalse%
\ gtg{\isacharunderscore}{\kern0pt}gzfW%
\isanewline%
}%
\SNIP{Hybrids-Paper-Statements:thm:gtg-gzfW-1}{%
\isa{{\isasymlbrakk}\isaconst{PSati}\ {\isasymin}\ \isavar{gp}{\isacharsemicolon}{\kern0pt}\ \isaconst{PInf}\ {\isasymin}\ \isavar{gp}{\isasymrbrakk}\ {\isasymLongrightarrow}\ \isaconst{gzfW}\ \isaconst{gzS}\ \isaconst{gzEq}\ \isaconst{gzMem}\ \isaconst{gzAll}\ {\isacharparenleft}{\kern0pt}\isaconst{wftx}\ \isaconst{gzE}{\isacharparenright}{\kern0pt}\ {\isacharparenleft}{\kern0pt}\isaconst{hstepx}\ \isaconst{gzE}{\isacharparenright}{\kern0pt}\ {\isacharparenleft}{\kern0pt}\isaconst{gtg{\isacharunderscore}{\kern0pt}ent}\ \isavar{gp}\ \isavar{lv}{\isacharparenright}{\kern0pt}\ \isaconst{gzEmp}\ \isaconst{gzPair}\ \isaconst{gzUni}\ \isaconst{gzPow}\ \isaconst{gzSep}\ \isaconst{gzRep}\ \isaconst{gzCh}\ \isaconst{gzOmg}}%
}%
\SNIP{Hybrids-Paper-Statements:thm:gtg-gzf-cut-fset-0}{%
\isakeywordONE{thm}\isamarkupfalse%
\ gtg{\isacharunderscore}{\kern0pt}gzf{\isacharunderscore}{\kern0pt}cut{\isacharunderscore}{\kern0pt}fset%
\isanewline%
}%
\SNIP{Hybrids-Paper-Statements:thm:gtg-gzf-cut-fset-1}{%
\isa{{\isasymlbrakk}\isaconst{gzf{\isacharunderscore}{\kern0pt}ent}\ \isavar{gp}\ {\isacharparenleft}{\kern0pt}\isavar{{\isasymDelta}}\ {\isacharbar}{\kern0pt}{\isasymunion}{\isacharbar}{\kern0pt}\ \isavar{{\isasymGamma}}{\isacharparenright}{\kern0pt}\ \isavar{c}{\isacharsemicolon}{\kern0pt}\ {\isasymAnd}\isabound{h}{\isachardot}{\kern0pt}\ \isabound{h}\ {\isacharbar}{\kern0pt}{\isasymin}{\isacharbar}{\kern0pt}\ \isavar{{\isasymDelta}}\ {\isasymLongrightarrow}\ \isaconst{gzf{\isacharunderscore}{\kern0pt}ent}\ \isavar{gp}\ \isavar{{\isasymGamma}}\ \isabound{h}{\isasymrbrakk}\ {\isasymLongrightarrow}\ \isaconst{gzf{\isacharunderscore}{\kern0pt}ent}\ \isavar{gp}\ \isavar{{\isasymGamma}}\ \isavar{c}}%
}%
\SNIP{Hybrids-Paper-Statements:thm:gtg-gzf-union-wk-0}{%
\isakeywordONE{thm}\isamarkupfalse%
\ gtg{\isacharunderscore}{\kern0pt}gzf{\isacharunderscore}{\kern0pt}union{\isacharunderscore}{\kern0pt}wk%
\isanewline%
}%
\SNIP{Hybrids-Paper-Statements:thm:gtg-gzf-union-wk-1}{%
\isa{\isaconst{gzf{\isacharunderscore}{\kern0pt}ent}\ \isavar{gp}\ \isavar{{\isasymGamma}}\ \isavar{c}\ {\isasymLongrightarrow}\ \isaconst{gzf{\isacharunderscore}{\kern0pt}ent}\ \isavar{gp}\ {\isacharparenleft}{\kern0pt}\isavar{{\isasymDelta}}\ {\isacharbar}{\kern0pt}{\isasymunion}{\isacharbar}{\kern0pt}\ \isavar{{\isasymGamma}}{\isacharparenright}{\kern0pt}\ \isavar{c}}%
}%
\SNIP{Hybrids-Paper-Statements:thm:gtg-inf-0}{%
\isakeywordONE{thm}\isamarkupfalse%
\ gtg{\isacharunderscore}{\kern0pt}inf%
\isanewline%
}%
\SNIP{Hybrids-Paper-Statements:thm:gtg-inf-1}{%
\isa{\isaconst{PInf}\ {\isasymin}\ \isavar{gp}\ {\isasymLongrightarrow}\ \isaconst{gsetW{\isacharunderscore}{\kern0pt}inf}\ \isaconst{gzS}\ \isaconst{gzEq}\ \isaconst{gzMem}\ \isaconst{gzAll}\ {\isacharparenleft}{\kern0pt}\isaconst{wftx}\ \isaconst{gzE}{\isacharparenright}{\kern0pt}\ {\isacharparenleft}{\kern0pt}\isaconst{hstepx}\ \isaconst{gzE}{\isacharparenright}{\kern0pt}\ {\isacharparenleft}{\kern0pt}\isaconst{gtg{\isacharunderscore}{\kern0pt}ent}\ \isavar{gp}\ \isavar{lv}{\isacharparenright}{\kern0pt}\ \isaconst{gzEmp}\ \isaconst{gzPair}\ \isaconst{gzUni}\ \isaconst{gzOmg}}%
}%
\SNIP{Hybrids-Paper-Statements:thm:gtg-nind-0}{%
\isakeywordONE{thm}\isamarkupfalse%
\ gtg{\isacharunderscore}{\kern0pt}nind%
\isanewline%
}%
\SNIP{Hybrids-Paper-Statements:thm:gtg-nind-1}{%
\isa{\isaconst{PNind}\ {\isasymin}\ \isavar{gp}\ {\isasymLongrightarrow}\ \isaconst{gcalc{\isacharunderscore}{\kern0pt}sig{\isacharunderscore}{\kern0pt}nind}\ {\isacharparenleft}{\kern0pt}\isaconst{wftx}\ \isaconst{gzE}{\isacharparenright}{\kern0pt}\ {\isacharparenleft}{\kern0pt}\isaconst{hstepx}\ \isaconst{gzE}{\isacharparenright}{\kern0pt}\ {\isacharparenleft}{\kern0pt}\isaconst{gtg{\isacharunderscore}{\kern0pt}ent}\ \isavar{gp}\ \isavar{lv}{\isacharparenright}{\kern0pt}}%
}%
\SNIP{Hybrids-Paper-Statements:thm:gtg-pib-0}{%
\isakeywordONE{thm}\isamarkupfalse%
\ gtg{\isacharunderscore}{\kern0pt}pib%
\isanewline%
}%
\SNIP{Hybrids-Paper-Statements:thm:gtg-pib-1}{%
\isa{\isaconst{gml{\isacharunderscore}{\kern0pt}pib}\ \isaconst{gzS}\ \isaconst{gzEq}\ \isaconst{gzMem}\ \isaconst{gzAll}\ {\isacharparenleft}{\kern0pt}\isaconst{wftx}\ \isaconst{gzE}{\isacharparenright}{\kern0pt}\ {\isacharparenleft}{\kern0pt}\isaconst{hstepx}\ \isaconst{gzE}{\isacharparenright}{\kern0pt}\ {\isacharparenleft}{\kern0pt}\isaconst{gtg{\isacharunderscore}{\kern0pt}ent}\ \isavar{gp}\ \isavar{lv}{\isacharparenright}{\kern0pt}\ \isaconst{gzEmp}\ \isaconst{gzPair}\ \isaconst{gzUni}\ \isaconst{gzPow}\ \isaconst{gzSep}\ \isaconst{gzRep}}%
}%
\SNIP{Hybrids-Paper-Statements:thm:gtg-pibC-ent-0}{%
\isakeywordONE{thm}\isamarkupfalse%
\ gtg{\isacharunderscore}{\kern0pt}pibC{\isacharunderscore}{\kern0pt}ent%
\isanewline%
}%
\SNIP{Hybrids-Paper-Statements:thm:gtg-pibC-ent-1}{%
\isa{\isaconst{gtg{\isacharunderscore}{\kern0pt}pibC}\ \isaconst{gzS}\ \isaconst{gzEq}\ \isaconst{gzMem}\ \isaconst{gzAll}\ {\isacharparenleft}{\kern0pt}\isaconst{wftx}\ \isaconst{gzE}{\isacharparenright}{\kern0pt}\ {\isacharparenleft}{\kern0pt}\isaconst{hstepx}\ \isaconst{gzE}{\isacharparenright}{\kern0pt}\ {\isacharparenleft}{\kern0pt}\isaconst{gtg{\isacharunderscore}{\kern0pt}ent}\ \isavar{gp}\ \isavar{lv}{\isacharparenright}{\kern0pt}\ \isaconst{gzEmp}\ \isaconst{gzPair}\ \isaconst{gzUni}\ \isaconst{gzPow}\ \isaconst{gzSep}\ \isaconst{gzRep}\ \isaconst{gzCh}}%
}%
\SNIP{Hybrids-Paper-Statements:thm:gtg-pure0-closed-0}{%
\isakeywordONE{thm}\isamarkupfalse%
\ gtg{\isacharunderscore}{\kern0pt}pure{\isadigit{0}}{\isacharunderscore}{\kern0pt}closed%
\isanewline%
}%
\SNIP{Hybrids-Paper-Statements:thm:gtg-pure0-closed-1}{%
\isa{\isaconst{gset{\isacharunderscore}{\kern0pt}ops{\isachardot}{\kern0pt}pure{\isacharunderscore}{\kern0pt}fm}\ \isaconst{gzEq}\ \isaconst{gzMem}\ \isaconst{gzAll}\ {\isadigit{0}}\ \isavar{{\isasymphi}}\ {\isasymLongrightarrow}\ \isaconst{Syntax{\isacharunderscore}{\kern0pt}Term{\isachardot}{\kern0pt}closed}\ \isavar{{\isasymphi}}}%
}%
\SNIP{Hybrids-Paper-Statements:thm:gtg-recs-0}{%
\isakeywordONE{thm}\isamarkupfalse%
\ gtg{\isacharunderscore}{\kern0pt}recs%
\isanewline%
}%
\SNIP{Hybrids-Paper-Statements:thm:gtg-recs-1}{%
\isa{\isaconst{PRecS}\ {\isasymin}\ \isavar{gp}\ {\isasymLongrightarrow}\ \isaconst{gsetW{\isacharunderscore}{\kern0pt}recs}\ \isaconst{gzS}\ \isaconst{gzEq}\ \isaconst{gzMem}\ \isaconst{gzAll}\ {\isacharparenleft}{\kern0pt}\isaconst{wftx}\ \isaconst{gzE}{\isacharparenright}{\kern0pt}\ {\isacharparenleft}{\kern0pt}\isaconst{hstepx}\ \isaconst{gzE}{\isacharparenright}{\kern0pt}\ {\isacharparenleft}{\kern0pt}\isaconst{gtg{\isacharunderscore}{\kern0pt}ent}\ \isavar{gp}\ \isavar{lv}{\isacharparenright}{\kern0pt}}%
}%
\SNIP{Hybrids-Paper-Statements:thm:gtg-rep-shape-0}{%
\isakeywordONE{thm}\isamarkupfalse%
\ gtg{\isacharunderscore}{\kern0pt}rep{\isacharunderscore}{\kern0pt}shape%
\isanewline%
}%
\SNIP{Hybrids-Paper-Statements:thm:gtg-rep-shape-1}{%
\isa{\isaconst{zf{\isacharunderscore}{\kern0pt}syntax{\isachardot}{\kern0pt}zf{\isacharunderscore}{\kern0pt}rep}\ {\isasymlbrace}\isaconst{roNot}{\isasymrbrace}\ {\isasymlbrace}\isaconst{roOr}{\isasymrbrace}\ {\isasymlbrace}\isaconst{roEq}{\isasymrbrace}\ {\isadigit{1}}{\isadigit{0}}\ {\isadigit{1}}{\isadigit{1}}\ \isavar{{\isasymphi}}\ {\isacharequal}{\kern0pt}\ \isaconst{trm{\isacharunderscore}{\kern0pt}all{\isacharunderscore}{\kern0pt}prim{\isachardot}{\kern0pt}trmAll}\ {\isadigit{1}}{\isadigit{1}}\ {\isacharparenleft}{\kern0pt}\isaconst{trm{\isacharunderscore}{\kern0pt}all{\isacharunderscore}{\kern0pt}prim{\isachardot}{\kern0pt}trmAll}\ {\isadigit{1}}{\isadigit{1}}\ {\isacharparenleft}{\kern0pt}\isaconst{trm{\isacharunderscore}{\kern0pt}all{\isacharunderscore}{\kern0pt}prim{\isachardot}{\kern0pt}trmAll}\ {\isadigit{1}}{\isadigit{1}}\ {\isacharparenleft}{\kern0pt}\isaconst{trm{\isacharunderscore}{\kern0pt}all{\isacharunderscore}{\kern0pt}prim{\isachardot}{\kern0pt}trmAll}\ {\isadigit{1}}{\isadigit{1}}\ {\isacharparenleft}{\kern0pt}\isaconst{trm{\isacharunderscore}{\kern0pt}rel{\isadigit{2}}{\isacharunderscore}{\kern0pt}prim{\isachardot}{\kern0pt}trmRel}\ {\isadigit{1}}{\isadigit{0}}\ {\isacharparenleft}{\kern0pt}\isaconst{trmVar}\ {\isadigit{2}}{\isacharparenright}{\kern0pt}\ {\isacharparenleft}{\kern0pt}\isaconst{trmVar}\ {\isadigit{3}}{\isacharparenright}{\kern0pt}\ \isactrlbold {\isasymand}\ \isaconst{zopen{\isadigit{2}}}\ {\isadigit{2}}\ {\isadigit{1}}\ {\isadigit{4}}\ \isavar{{\isasymphi}}\ \isactrlbold {\isasymand}\ \isaconst{zopen{\isadigit{2}}}\ {\isadigit{2}}\ {\isadigit{0}}\ {\isadigit{4}}\ \isavar{{\isasymphi}}\ \isactrlbold {\isasymlongrightarrow}\ \isaconst{trmVar}\ {\isadigit{1}}\ \isactrlbold {\isacharequal}{\kern0pt}\ \isactrlbold v\isactrlsub {\isadigit{0}}{\isacharparenright}{\kern0pt}{\isacharparenright}{\kern0pt}{\isacharparenright}{\kern0pt}\ \isactrlbold {\isasymlongrightarrow}\ \isactrlbold {\isasymnot}\isaconst{trm{\isacharunderscore}{\kern0pt}all{\isacharunderscore}{\kern0pt}prim{\isachardot}{\kern0pt}trmAll}\ {\isadigit{1}}{\isadigit{1}}\ {\isacharparenleft}{\kern0pt}\isactrlbold {\isasymnot}\isaconst{trm{\isacharunderscore}{\kern0pt}all{\isacharunderscore}{\kern0pt}prim{\isachardot}{\kern0pt}trmAll}\ {\isadigit{1}}{\isadigit{1}}\ {\isacharparenleft}{\kern0pt}\isaconst{trm{\isacharunderscore}{\kern0pt}rel{\isadigit{2}}{\isacharunderscore}{\kern0pt}prim{\isachardot}{\kern0pt}trmRel}\ {\isadigit{1}}{\isadigit{0}}\ \isactrlbold v\isactrlsub {\isadigit{0}}\ {\isacharparenleft}{\kern0pt}\isaconst{trmVar}\ {\isadigit{1}}{\isacharparenright}{\kern0pt}\ \isactrlbold {\isasymlongleftrightarrow}\ \isactrlbold {\isasymnot}\isaconst{trm{\isacharunderscore}{\kern0pt}all{\isacharunderscore}{\kern0pt}prim{\isachardot}{\kern0pt}trmAll}\ {\isadigit{1}}{\isadigit{1}}\ {\isacharparenleft}{\kern0pt}\isactrlbold {\isasymnot}{\isacharparenleft}{\kern0pt}\isaconst{trm{\isacharunderscore}{\kern0pt}rel{\isadigit{2}}{\isacharunderscore}{\kern0pt}prim{\isachardot}{\kern0pt}trmRel}\ {\isadigit{1}}{\isadigit{0}}\ \isactrlbold v\isactrlsub {\isadigit{0}}\ {\isacharparenleft}{\kern0pt}\isaconst{trmVar}\ {\isadigit{3}}{\isacharparenright}{\kern0pt}\ \isactrlbold {\isasymand}\ \isaconst{zopen{\isadigit{2}}}\ {\isadigit{0}}\ {\isadigit{1}}\ {\isadigit{4}}\ \isavar{{\isasymphi}}{\isacharparenright}{\kern0pt}{\isacharparenright}{\kern0pt}{\isacharparenright}{\kern0pt}{\isacharparenright}{\kern0pt}{\isacharparenright}{\kern0pt}}%
}%
\SNIP{Hybrids-Paper-Statements:thm:gtg-rz-zd0-0}{%
\isakeywordONE{thm}\isamarkupfalse%
\ gtg{\isacharunderscore}{\kern0pt}rz{\isacharunderscore}{\kern0pt}zd{\isadigit{0}}%
\isanewline%
}%
\SNIP{Hybrids-Paper-Statements:thm:gtg-rz-zd0-1}{%
\isa{\isaconst{zf{\isacharunderscore}{\kern0pt}syntax{\isachardot}{\kern0pt}zz{\isacharunderscore}{\kern0pt}zwf}\ {\isasymlbrace}\isaconst{roNot}{\isasymrbrace}\ {\isasymlbrace}\isaconst{roOr}{\isasymrbrace}\ {\isasymlbrace}\isaconst{roEq}{\isasymrbrace}\ {\isadigit{1}}{\isadigit{0}}\ {\isadigit{1}}{\isadigit{1}}\ \isavar{{\isasymphi}}\ {\isasymLongrightarrow}\ \isaconst{gtg{\isacharunderscore}{\kern0pt}zd{\isadigit{0}}}\ {\isacharparenleft}{\kern0pt}\isaconst{gtg{\isacharunderscore}{\kern0pt}rz}\ \isavar{k}\ \isavar{{\isasymphi}}{\isacharparenright}{\kern0pt}}%
}%
\SNIP{Hybrids-Paper-Statements:thm:gtg-sati-0}{%
\isakeywordONE{thm}\isamarkupfalse%
\ gtg{\isacharunderscore}{\kern0pt}sati%
\isanewline%
}%
\SNIP{Hybrids-Paper-Statements:thm:gtg-sati-1}{%
\isa{\isaconst{PSati}\ {\isasymin}\ \isavar{gp}\ {\isasymLongrightarrow}\ \isaconst{gsetW{\isacharunderscore}{\kern0pt}sati}\ \isaconst{gzS}\ \isaconst{gzEq}\ \isaconst{gzMem}\ \isaconst{gzAll}\ {\isacharparenleft}{\kern0pt}\isaconst{wftx}\ \isaconst{gzE}{\isacharparenright}{\kern0pt}\ {\isacharparenleft}{\kern0pt}\isaconst{hstepx}\ \isaconst{gzE}{\isacharparenright}{\kern0pt}\ {\isacharparenleft}{\kern0pt}\isaconst{gtg{\isacharunderscore}{\kern0pt}ent}\ \isavar{gp}\ \isavar{lv}{\isacharparenright}{\kern0pt}}%
}%
\SNIP{Hybrids-Paper-Statements:thm:gtg-tr-cAxA-0}{%
\isakeywordONE{thm}\isamarkupfalse%
\ gtg{\isacharunderscore}{\kern0pt}tr{\isacharunderscore}{\kern0pt}cAxA%
\isanewline%
}%
\SNIP{Hybrids-Paper-Statements:thm:gtg-tr-cAxA-1}{%
\isa{\isaconst{gset{\isacharunderscore}{\kern0pt}ops{\isachardot}{\kern0pt}gz{\isacharunderscore}{\kern0pt}tr}\ \isaconst{gzEq}\ \isaconst{gzMem}\ \isaconst{gzAll}\ \isaconst{gtg{\isacharunderscore}{\kern0pt}cAxA}\ {\isacharequal}{\kern0pt}\ \isaconst{gset{\isacharunderscore}{\kern0pt}ops{\isachardot}{\kern0pt}gtg{\isacharunderscore}{\kern0pt}A}\ \isaconst{gzEq}\ \isaconst{gzMem}\ \isaconst{gzAll}}%
}%
\SNIP{Hybrids-Paper-Statements:thm:gtg-tr-cT-0}{%
\isakeywordONE{thm}\isamarkupfalse%
\ gtg{\isacharunderscore}{\kern0pt}tr{\isacharunderscore}{\kern0pt}cT%
\isanewline%
}%
\SNIP{Hybrids-Paper-Statements:thm:gtg-tr-cT-1}{%
\isa{\isaconst{gset{\isacharunderscore}{\kern0pt}ops{\isachardot}{\kern0pt}gz{\isacharunderscore}{\kern0pt}tr}\ \isaconst{gzEq}\ \isaconst{gzMem}\ \isaconst{gzAll}\ {\isacharparenleft}{\kern0pt}\isaconst{gtg{\isacharunderscore}{\kern0pt}cT}\ \isavar{k}{\isacharparenright}{\kern0pt}\ {\isacharequal}{\kern0pt}\ \isaconst{gset{\isacharunderscore}{\kern0pt}ops{\isachardot}{\kern0pt}gtg{\isacharunderscore}{\kern0pt}T}\ \isaconst{gzEq}\ \isaconst{gzMem}\ \isaconst{gzAll}\ \isavar{k}}%
}%
\SNIP{Hybrids-Paper-Statements:thm:gtg-tr-cUniv0-0}{%
\isakeywordONE{thm}\isamarkupfalse%
\ gtg{\isacharunderscore}{\kern0pt}tr{\isacharunderscore}{\kern0pt}cUniv{\isadigit{0}}%
\isanewline%
}%
\SNIP{Hybrids-Paper-Statements:thm:gtg-tr-cUniv0-1}{%
\isa{\isaconst{gset{\isacharunderscore}{\kern0pt}ops{\isachardot}{\kern0pt}gz{\isacharunderscore}{\kern0pt}tr}\ \isaconst{gzEq}\ \isaconst{gzMem}\ \isaconst{gzAll}\ \isaconst{gtg{\isacharunderscore}{\kern0pt}cUniv{\isadigit{0}}}\ {\isacharequal}{\kern0pt}\ \isaconst{gml{\isacharunderscore}{\kern0pt}uZ}}%
}%
\SNIP{Hybrids-Paper-Statements:thm:gtg-wf-cAxA-0}{%
\isakeywordONE{thm}\isamarkupfalse%
\ gtg{\isacharunderscore}{\kern0pt}wf{\isacharunderscore}{\kern0pt}cAxA%
\isanewline%
}%
\SNIP{Hybrids-Paper-Statements:thm:gtg-wf-cAxA-1}{%
\isa{\isaconst{zf{\isacharunderscore}{\kern0pt}syntax{\isachardot}{\kern0pt}zz{\isacharunderscore}{\kern0pt}zwf}\ {\isasymlbrace}\isaconst{roNot}{\isasymrbrace}\ {\isasymlbrace}\isaconst{roOr}{\isasymrbrace}\ {\isasymlbrace}\isaconst{roEq}{\isasymrbrace}\ {\isadigit{1}}{\isadigit{0}}\ {\isadigit{1}}{\isadigit{1}}\ \isaconst{gtg{\isacharunderscore}{\kern0pt}cAxA}}%
}%
\SNIP{Hybrids-Paper-Statements:thm:gtg-wf-cT-0}{%
\isakeywordONE{thm}\isamarkupfalse%
\ gtg{\isacharunderscore}{\kern0pt}wf{\isacharunderscore}{\kern0pt}cT%
\isanewline%
}%
\SNIP{Hybrids-Paper-Statements:thm:gtg-wf-cT-1}{%
\isa{\isaconst{zf{\isacharunderscore}{\kern0pt}syntax{\isachardot}{\kern0pt}zz{\isacharunderscore}{\kern0pt}zwf}\ {\isasymlbrace}\isaconst{roNot}{\isasymrbrace}\ {\isasymlbrace}\isaconst{roOr}{\isasymrbrace}\ {\isasymlbrace}\isaconst{roEq}{\isasymrbrace}\ {\isadigit{1}}{\isadigit{0}}\ {\isadigit{1}}{\isadigit{1}}\ {\isacharparenleft}{\kern0pt}\isaconst{gtg{\isacharunderscore}{\kern0pt}cT}\ \isavar{k}{\isacharparenright}{\kern0pt}}%
}%
\SNIP{Hybrids-Paper-Statements:thm:gtg-zfax-closed-0}{%
\isakeywordONE{thm}\isamarkupfalse%
\ gtg{\isacharunderscore}{\kern0pt}zfax{\isacharunderscore}{\kern0pt}closed%
\isanewline%
}%
\SNIP{Hybrids-Paper-Statements:thm:gtg-zfax-closed-1}{%
\isa{\isaconst{gtg{\isacharunderscore}{\kern0pt}zfax}\ \isavar{ax}\ {\isasymLongrightarrow}\ \isaconst{Syntax{\isacharunderscore}{\kern0pt}Term{\isachardot}{\kern0pt}closed}\ \isavar{ax}}%
}%
\SNIP{Hybrids-Paper-Statements:thm:gtg-zv-cUnivF-D-0}{%
\isakeywordONE{thm}\isamarkupfalse%
\ gtg{\isacharunderscore}{\kern0pt}zv{\isacharunderscore}{\kern0pt}cUnivF{\isacharunderscore}{\kern0pt}D%
\isanewline%
}%
\SNIP{Hybrids-Paper-Statements:thm:gtg-zv-cUnivF-D-1}{%
\isa{\isaconst{gtg{\isacharunderscore}{\kern0pt}zv}\ {\isacharparenleft}{\kern0pt}{\isasymlambda}{\isacharunderscore}{\kern0pt}{\isachardot}{\kern0pt}\ \isaconst{True}{\isacharparenright}{\kern0pt}\ \isavar{m}\ \isavar{{\isasymeta}}\ \isaconst{gtg{\isacharunderscore}{\kern0pt}cUnivF}\ {\isasymLongrightarrow}\ {\isasymexists}\isabound{e}{\isachardot}{\kern0pt}\ \isavar{m}\ \isabound{e}\ {\isacharparenleft}{\kern0pt}\isavar{{\isasymeta}}\ {\isadigit{0}}{\isacharparenright}{\kern0pt}\ {\isasymand}\ {\isacharparenleft}{\kern0pt}{\isasymforall}\isabound{z}{\isachardot}{\kern0pt}\ {\isasymnot}\ \isavar{m}\ \isabound{z}\ \isabound{e}{\isacharparenright}{\kern0pt}\isasep\isanewline%
}%
\SNIP{Hybrids-Paper-Statements:thm:gtg-zv-cUnivF-D-2}{%
{\isasymlbrakk}\isaconst{gtg{\isacharunderscore}{\kern0pt}zv}\ {\isacharparenleft}{\kern0pt}{\isasymlambda}{\isacharunderscore}{\kern0pt}{\isachardot}{\kern0pt}\ \isaconst{True}{\isacharparenright}{\kern0pt}\ \isavar{m}\ \isavar{{\isasymeta}}\ \isaconst{gtg{\isacharunderscore}{\kern0pt}cUnivF}{\isacharsemicolon}{\kern0pt}\ \isavar{m}\ \isavar{x}\ {\isacharparenleft}{\kern0pt}\isavar{{\isasymeta}}\ {\isadigit{0}}{\isacharparenright}{\kern0pt}{\isasymrbrakk}\ {\isasymLongrightarrow}\ {\isasymexists}\isabound{p}{\isachardot}{\kern0pt}\ \isavar{m}\ \isabound{p}\ {\isacharparenleft}{\kern0pt}\isavar{{\isasymeta}}\ {\isadigit{0}}{\isacharparenright}{\kern0pt}\ {\isasymand}\ \isavar{m}\ \isavar{x}\ \isabound{p}}%
}%
\SNIP{Hybrids-Paper-Statements:thm:gtg-zv-cong-0}{%
\isakeywordONE{thm}\isamarkupfalse%
\ gtg{\isacharunderscore}{\kern0pt}zv{\isacharunderscore}{\kern0pt}cong%
\isanewline%
}%
\SNIP{Hybrids-Paper-Statements:thm:gtg-zv-cong-1}{%
\isa{{\isasymlbrakk}\isaconst{zf{\isacharunderscore}{\kern0pt}syntax{\isachardot}{\kern0pt}zz{\isacharunderscore}{\kern0pt}zwf}\ {\isasymlbrace}\isaconst{roNot}{\isasymrbrace}\ {\isasymlbrace}\isaconst{roOr}{\isasymrbrace}\ {\isasymlbrace}\isaconst{roEq}{\isasymrbrace}\ {\isadigit{1}}{\isadigit{0}}\ {\isadigit{1}}{\isadigit{1}}\ \isavar{{\isasymphi}}{\isacharsemicolon}{\kern0pt}\ {\isasymAnd}\isabound{i}{\isachardot}{\kern0pt}\ \isaconst{free}\ \isabound{i}\ \isavar{{\isasymphi}}\ {\isasymLongrightarrow}\ \isavar{{\isasymeta}}\ \isabound{i}\ {\isacharequal}{\kern0pt}\ \isavar{{\isasymeta}{\isacharprime}{\kern0pt}}\ \isabound{i}{\isasymrbrakk}\ {\isasymLongrightarrow}\ \isaconst{gtg{\isacharunderscore}{\kern0pt}zv}\ \isavar{P}\ \isavar{m}\ \isavar{{\isasymeta}}\ \isavar{{\isasymphi}}\ {\isacharequal}{\kern0pt}\ \isaconst{gtg{\isacharunderscore}{\kern0pt}zv}\ \isavar{P}\ \isavar{m}\ \isavar{{\isasymeta}{\isacharprime}{\kern0pt}}\ \isavar{{\isasymphi}}}%
}%
\SNIP{Hybrids-Paper-Statements:thm:gtg-zv-ext-0}{%
\isakeywordONE{thm}\isamarkupfalse%
\ gtg{\isacharunderscore}{\kern0pt}zv{\isacharunderscore}{\kern0pt}ext%
\isanewline%
}%
\SNIP{Hybrids-Paper-Statements:thm:gtg-zv-ext-1}{%
\isa{\isaconst{gtg{\isacharunderscore}{\kern0pt}zv}\ \isavar{P}\ \isavar{m}\ \isavar{{\isasymeta}}\ {\isacharparenleft}{\kern0pt}\isaconst{zf{\isacharunderscore}{\kern0pt}syntax{\isachardot}{\kern0pt}zf{\isacharunderscore}{\kern0pt}ext}\ {\isasymlbrace}\isaconst{roNot}{\isasymrbrace}\ {\isasymlbrace}\isaconst{roOr}{\isasymrbrace}\ {\isasymlbrace}\isaconst{roEq}{\isasymrbrace}\ {\isadigit{1}}{\isadigit{0}}\ {\isadigit{1}}{\isadigit{1}}{\isacharparenright}{\kern0pt}\ {\isacharequal}{\kern0pt}\ {\isacharparenleft}{\kern0pt}{\isasymforall}\isabound{x}{\isachardot}{\kern0pt}\ \isavar{P}\ \isabound{x}\ {\isasymlongrightarrow}\ {\isacharparenleft}{\kern0pt}{\isasymforall}\isabound{y}{\isachardot}{\kern0pt}\ \isavar{P}\ \isabound{y}\ {\isasymlongrightarrow}\ {\isacharparenleft}{\kern0pt}{\isasymforall}\isabound{z}{\isachardot}{\kern0pt}\ \isavar{P}\ \isabound{z}\ {\isasymlongrightarrow}\ \isavar{m}\ \isabound{z}\ \isabound{x}\ {\isacharequal}{\kern0pt}\ \isavar{m}\ \isabound{z}\ \isabound{y}{\isacharparenright}{\kern0pt}\ {\isasymlongrightarrow}\ \isabound{x}\ {\isacharequal}{\kern0pt}\ \isabound{y}{\isacharparenright}{\kern0pt}{\isacharparenright}{\kern0pt}}%
}%
\SNIP{Hybrids-Paper-Statements:thm:gtg-zv-p1-down-0}{%
\isakeywordONE{thm}\isamarkupfalse%
\ gtg{\isacharunderscore}{\kern0pt}zv{\isacharunderscore}{\kern0pt}p{\isadigit{1}}{\isacharunderscore}{\kern0pt}down%
\isanewline%
}%
\SNIP{Hybrids-Paper-Statements:thm:gtg-zv-p1-down-1}{%
\isa{{\isasymlbrakk}\isaconst{gtg{\isacharunderscore}{\kern0pt}zp{\isadigit{1}}}\ \isavar{{\isasymphi}}{\isacharsemicolon}{\kern0pt}\ {\isasymAnd}\isabound{x}\ \isabound{y}{\isachardot}{\kern0pt}\ {\isasymlbrakk}\isavar{m}\ \isabound{x}\ \isabound{y}{\isacharsemicolon}{\kern0pt}\ \isavar{m}\ \isabound{y}\ \isavar{u}{\isasymrbrakk}\ {\isasymLongrightarrow}\ \isavar{m}\ \isabound{x}\ \isavar{u}{\isacharsemicolon}{\kern0pt}\ {\isasymAnd}\isabound{i}{\isachardot}{\kern0pt}\ \isaconst{free}\ \isabound{i}\ \isavar{{\isasymphi}}\ {\isasymLongrightarrow}\ \isavar{m}\ {\isacharparenleft}{\kern0pt}\isavar{{\isasymeta}}\ \isabound{i}{\isacharparenright}{\kern0pt}\ \isavar{u}{\isacharsemicolon}{\kern0pt}\ \isaconst{gtg{\isacharunderscore}{\kern0pt}zv}\ \isavar{P}\ \isavar{m}\ \isavar{{\isasymeta}}\ \isavar{{\isasymphi}}{\isasymrbrakk}\ {\isasymLongrightarrow}\ \isaconst{gtg{\isacharunderscore}{\kern0pt}zv}\ {\isacharparenleft}{\kern0pt}{\isasymlambda}\isabound{z}{\isachardot}{\kern0pt}\ \isavar{P}\ \isabound{z}\ {\isasymand}\ \isavar{m}\ \isabound{z}\ \isavar{u}{\isacharparenright}{\kern0pt}\ \isavar{m}\ \isavar{{\isasymeta}}\ \isavar{{\isasymphi}}}%
}%
\SNIP{Hybrids-Paper-Statements:thm:gtg-zv-ren-0}{%
\isakeywordONE{thm}\isamarkupfalse%
\ gtg{\isacharunderscore}{\kern0pt}zv{\isacharunderscore}{\kern0pt}ren%
\isanewline%
}%
\SNIP{Hybrids-Paper-Statements:thm:gtg-zv-ren-1}{%
\isa{{\isasymlbrakk}\isaconst{zf{\isacharunderscore}{\kern0pt}syntax{\isachardot}{\kern0pt}zz{\isacharunderscore}{\kern0pt}zwf}\ {\isasymlbrace}\isaconst{roNot}{\isasymrbrace}\ {\isasymlbrace}\isaconst{roOr}{\isasymrbrace}\ {\isasymlbrace}\isaconst{roEq}{\isasymrbrace}\ {\isadigit{1}}{\isadigit{0}}\ {\isadigit{1}}{\isadigit{1}}\ \isavar{{\isasymphi}}{\isacharsemicolon}{\kern0pt}\ {\isasymAnd}\isabound{i}{\isachardot}{\kern0pt}\ \isavar{{\isasymtheta}}\ \isabound{i}\ {\isacharequal}{\kern0pt}\ \isaconst{trmVar}\ {\isacharparenleft}{\kern0pt}\isavar{f}\ \isabound{i}{\isacharparenright}{\kern0pt}{\isasymrbrakk}\ {\isasymLongrightarrow}\ \isaconst{gtg{\isacharunderscore}{\kern0pt}zv}\ \isavar{P}\ \isavar{m}\ \isavar{{\isasymeta}}\ {\isacharparenleft}{\kern0pt}\isavar{{\isasymtheta}}\ {\isasymdownharpoonleft}\ \isavar{{\isasymphi}}{\isacharparenright}{\kern0pt}\ {\isacharequal}{\kern0pt}\ \isaconst{gtg{\isacharunderscore}{\kern0pt}zv}\ \isavar{P}\ \isavar{m}\ {\isacharparenleft}{\kern0pt}\isavar{{\isasymeta}}\ {\isasymcirc}\ \isavar{f}{\isacharparenright}{\kern0pt}\ \isavar{{\isasymphi}}}%
}%
\SNIP{Hybrids-Paper-Statements:thm:gtg-zv-rep-0}{%
\isakeywordONE{thm}\isamarkupfalse%
\ gtg{\isacharunderscore}{\kern0pt}zv{\isacharunderscore}{\kern0pt}rep%
\isanewline%
}%
\SNIP{Hybrids-Paper-Statements:thm:gtg-zv-rep-1}{%
\isa{\isaconst{zf{\isacharunderscore}{\kern0pt}syntax{\isachardot}{\kern0pt}zz{\isacharunderscore}{\kern0pt}zwf}\ {\isasymlbrace}\isaconst{roNot}{\isasymrbrace}\ {\isasymlbrace}\isaconst{roOr}{\isasymrbrace}\ {\isasymlbrace}\isaconst{roEq}{\isasymrbrace}\ {\isadigit{1}}{\isadigit{0}}\ {\isadigit{1}}{\isadigit{1}}\ \isavar{{\isasymphi}}\ {\isasymLongrightarrow}\ \isaconst{gtg{\isacharunderscore}{\kern0pt}zv}\ \isavar{P}\ \isavar{m}\ \isavar{{\isasymeta}}\ {\isacharparenleft}{\kern0pt}\isaconst{zf{\isacharunderscore}{\kern0pt}syntax{\isachardot}{\kern0pt}zf{\isacharunderscore}{\kern0pt}rep}\ {\isasymlbrace}\isaconst{roNot}{\isasymrbrace}\ {\isasymlbrace}\isaconst{roOr}{\isasymrbrace}\ {\isasymlbrace}\isaconst{roEq}{\isasymrbrace}\ {\isadigit{1}}{\isadigit{0}}\ {\isadigit{1}}{\isadigit{1}}\ \isavar{{\isasymphi}}{\isacharparenright}{\kern0pt}\ {\isacharequal}{\kern0pt}\ {\isacharparenleft}{\kern0pt}{\isasymforall}\isabound{A}{\isachardot}{\kern0pt}\ \isavar{P}\ \isabound{A}\ {\isasymlongrightarrow}\ {\isacharparenleft}{\kern0pt}{\isasymforall}\isabound{x}{\isachardot}{\kern0pt}\ \isavar{P}\ \isabound{x}\ {\isasymlongrightarrow}\ {\isacharparenleft}{\kern0pt}{\isasymforall}\isabound{y}{\isachardot}{\kern0pt}\ \isavar{P}\ \isabound{y}\ {\isasymlongrightarrow}\ {\isacharparenleft}{\kern0pt}{\isasymforall}\isabound{z}{\isachardot}{\kern0pt}\ \isavar{P}\ \isabound{z}\ {\isasymlongrightarrow}\ \isavar{m}\ \isabound{x}\ \isabound{A}\ {\isasymand}\ \isaconst{gtg{\isacharunderscore}{\kern0pt}zv}\ \isavar{P}\ \isavar{m}\ {\isacharparenleft}{\kern0pt}\isaconst{case{\isacharunderscore}{\kern0pt}nat}\ \isabound{x}\ {\isacharparenleft}{\kern0pt}\isaconst{case{\isacharunderscore}{\kern0pt}nat}\ \isabound{y}\ \isavar{{\isasymeta}}{\isacharparenright}{\kern0pt}{\isacharparenright}{\kern0pt}\ \isavar{{\isasymphi}}\ {\isasymand}\ \isaconst{gtg{\isacharunderscore}{\kern0pt}zv}\ \isavar{P}\ \isavar{m}\ {\isacharparenleft}{\kern0pt}\isaconst{case{\isacharunderscore}{\kern0pt}nat}\ \isabound{x}\ {\isacharparenleft}{\kern0pt}\isaconst{case{\isacharunderscore}{\kern0pt}nat}\ \isabound{z}\ \isavar{{\isasymeta}}{\isacharparenright}{\kern0pt}{\isacharparenright}{\kern0pt}\ \isavar{{\isasymphi}}\ {\isasymlongrightarrow}\ \isabound{y}\ {\isacharequal}{\kern0pt}\ \isabound{z}{\isacharparenright}{\kern0pt}{\isacharparenright}{\kern0pt}{\isacharparenright}{\kern0pt}\ {\isasymlongrightarrow}\ {\isacharparenleft}{\kern0pt}{\isasymexists}\isabound{B}{\isachardot}{\kern0pt}\ \isavar{P}\ \isabound{B}\ {\isasymand}\ {\isacharparenleft}{\kern0pt}{\isasymforall}\isabound{w}{\isachardot}{\kern0pt}\ \isavar{P}\ \isabound{w}\ {\isasymlongrightarrow}\ \isavar{m}\ \isabound{w}\ \isabound{B}\ {\isacharequal}{\kern0pt}\ {\isacharparenleft}{\kern0pt}{\isasymexists}\isabound{x}{\isachardot}{\kern0pt}\ \isavar{P}\ \isabound{x}\ {\isasymand}\ \isavar{m}\ \isabound{x}\ \isabound{A}\ {\isasymand}\ \isaconst{gtg{\isacharunderscore}{\kern0pt}zv}\ \isavar{P}\ \isavar{m}\ {\isacharparenleft}{\kern0pt}\isaconst{case{\isacharunderscore}{\kern0pt}nat}\ \isabound{x}\ {\isacharparenleft}{\kern0pt}\isaconst{case{\isacharunderscore}{\kern0pt}nat}\ \isabound{w}\ \isavar{{\isasymeta}}{\isacharparenright}{\kern0pt}{\isacharparenright}{\kern0pt}\ \isavar{{\isasymphi}}{\isacharparenright}{\kern0pt}{\isacharparenright}{\kern0pt}{\isacharparenright}{\kern0pt}{\isacharparenright}{\kern0pt}}%
}%
\SNIP{Hybrids-Paper-Statements:thm:gtg-zv-rz-0}{%
\isakeywordONE{thm}\isamarkupfalse%
\ gtg{\isacharunderscore}{\kern0pt}zv{\isacharunderscore}{\kern0pt}rz%
\isanewline%
}%
\SNIP{Hybrids-Paper-Statements:thm:gtg-zv-rz-1}{%
\isa{\isaconst{zf{\isacharunderscore}{\kern0pt}syntax{\isachardot}{\kern0pt}zz{\isacharunderscore}{\kern0pt}zwf}\ {\isasymlbrace}\isaconst{roNot}{\isasymrbrace}\ {\isasymlbrace}\isaconst{roOr}{\isasymrbrace}\ {\isasymlbrace}\isaconst{roEq}{\isasymrbrace}\ {\isadigit{1}}{\isadigit{0}}\ {\isadigit{1}}{\isadigit{1}}\ \isavar{{\isasymphi}}\ {\isasymLongrightarrow}\ \isaconst{gtg{\isacharunderscore}{\kern0pt}zv}\ \isavar{P}\ \isavar{m}\ \isavar{{\isasymeta}}\ {\isacharparenleft}{\kern0pt}\isaconst{gtg{\isacharunderscore}{\kern0pt}rz}\ \isavar{k}\ \isavar{{\isasymphi}}{\isacharparenright}{\kern0pt}\ {\isacharequal}{\kern0pt}\ \isaconst{gtg{\isacharunderscore}{\kern0pt}zv}\ {\isacharparenleft}{\kern0pt}{\isasymlambda}\isabound{z}{\isachardot}{\kern0pt}\ \isavar{P}\ \isabound{z}\ {\isasymand}\ \isavar{m}\ \isabound{z}\ {\isacharparenleft}{\kern0pt}\isavar{{\isasymeta}}\ \isavar{k}{\isacharparenright}{\kern0pt}{\isacharparenright}{\kern0pt}\ \isavar{m}\ \isavar{{\isasymeta}}\ \isavar{{\isasymphi}}}%
}%
\SNIP{Hybrids-Paper-Statements:thm:gtg-zv-zcl-I-0}{%
\isakeywordONE{thm}\isamarkupfalse%
\ gtg{\isacharunderscore}{\kern0pt}zv{\isacharunderscore}{\kern0pt}zcl{\isacharunderscore}{\kern0pt}I%
\isanewline%
}%
\SNIP{Hybrids-Paper-Statements:thm:gtg-zv-zcl-I-1}{%
\isa{{\isacharparenleft}{\kern0pt}{\isasymAnd}\isabound{{\isasymeta}{\isacharprime}{\kern0pt}}{\isachardot}{\kern0pt}\ {\isacharparenleft}{\kern0pt}{\isasymAnd}\isabound{i}{\isachardot}{\kern0pt}\ \isabound{i}\ {\isacharless}{\kern0pt}\ \isavar{n}\ {\isasymLongrightarrow}\ \isavar{P}\ {\isacharparenleft}{\kern0pt}\isabound{{\isasymeta}{\isacharprime}{\kern0pt}}\ \isabound{i}{\isacharparenright}{\kern0pt}{\isacharparenright}{\kern0pt}\ {\isasymLongrightarrow}\ \isaconst{gtg{\isacharunderscore}{\kern0pt}zv}\ \isavar{P}\ \isavar{m}\ \isabound{{\isasymeta}{\isacharprime}{\kern0pt}}\ \isavar{{\isasymphi}}{\isacharparenright}{\kern0pt}\ {\isasymLongrightarrow}\ \isaconst{gtg{\isacharunderscore}{\kern0pt}zv}\ \isavar{P}\ \isavar{m}\ \isavar{{\isasymeta}}\ {\isacharparenleft}{\kern0pt}\isaconst{gtg{\isacharunderscore}{\kern0pt}zcl}\ \isavar{n}\ \isavar{{\isasymphi}}{\isacharparenright}{\kern0pt}}%
}%
\SNIP{Hybrids-Paper-Statements:thm:gtgc-closed-cAxA-0}{%
\isakeywordONE{thm}\isamarkupfalse%
\ gtgc{\isacharunderscore}{\kern0pt}closed{\isacharunderscore}{\kern0pt}cAxA%
\isanewline%
}%
\SNIP{Hybrids-Paper-Statements:thm:gtgc-closed-cAxA-1}{%
\isa{\isaconst{Syntax{\isacharunderscore}{\kern0pt}Term{\isachardot}{\kern0pt}closed}\ \isaconst{gtg{\isacharunderscore}{\kern0pt}cAxA}}%
}%
\SNIP{Hybrids-Paper-Statements:thm:gx-prf-memD-0}{%
\isakeywordONE{thm}\isamarkupfalse%
\ gx{\isacharunderscore}{\kern0pt}prf{\isacharunderscore}{\kern0pt}memD%
\isanewline%
}%
\SNIP{Hybrids-Paper-Statements:thm:gx-prf-memD-1}{%
\isa{{\isasymlbrakk}\isaconst{zf{\isacharunderscore}{\kern0pt}syntax{\isachardot}{\kern0pt}zz{\isacharunderscore}{\kern0pt}xwf{\isacharunderscore}{\kern0pt}prf}\ {\isasymlbrace}\isaconst{roNot}{\isasymrbrace}\ {\isasymlbrace}\isaconst{roOr}{\isasymrbrace}\ {\isasymlbrace}\isaconst{roEq}{\isasymrbrace}\ {\isadigit{1}}{\isadigit{0}}\ {\isadigit{1}}{\isadigit{1}}\ \isavar{X}\ \isavar{ar}\ \isavar{P}{\isacharsemicolon}{\kern0pt}\ \isavar{P}\ {\isasymC}{\isasymlbrakk}\isavar{H}\ {\isasymturnstile}\ \isavar{d}{\isasymrbrakk}{\isasymrbrakk}\ {\isasymLongrightarrow}\ {\isacharparenleft}{\kern0pt}{\isasymforall}\isabound{{\isasympsi}}{\isachardot}{\kern0pt}\ \isabound{{\isasympsi}}\ {\isacharbar}{\kern0pt}{\isasymin}{\isacharbar}{\kern0pt}\ \isavar{H}\ {\isasymlongrightarrow}\ \isaconst{zf{\isacharunderscore}{\kern0pt}syntax{\isachardot}{\kern0pt}zz{\isacharunderscore}{\kern0pt}xwf}\ {\isasymlbrace}\isaconst{roNot}{\isasymrbrace}\ {\isasymlbrace}\isaconst{roOr}{\isasymrbrace}\ {\isasymlbrace}\isaconst{roEq}{\isasymrbrace}\ {\isadigit{1}}{\isadigit{0}}\ {\isadigit{1}}{\isadigit{1}}\ \isavar{X}\ \isavar{ar}\ \isabound{{\isasympsi}}{\isacharparenright}{\kern0pt}\ {\isasymand}\ \isaconst{zf{\isacharunderscore}{\kern0pt}syntax{\isachardot}{\kern0pt}zz{\isacharunderscore}{\kern0pt}xwf}\ {\isasymlbrace}\isaconst{roNot}{\isasymrbrace}\ {\isasymlbrace}\isaconst{roOr}{\isasymrbrace}\ {\isasymlbrace}\isaconst{roEq}{\isasymrbrace}\ {\isadigit{1}}{\isadigit{0}}\ {\isadigit{1}}{\isadigit{1}}\ \isavar{X}\ \isavar{ar}\ \isavar{d}}%
}%
\SNIP{Hybrids-Paper-Statements:thm:gxd-ax-0}{%
\isakeywordONE{thm}\isamarkupfalse%
\ gxd{\isacharunderscore}{\kern0pt}ax%
\isanewline%
}%
\SNIP{Hybrids-Paper-Statements:thm:gxd-ax-1}{%
\isa{\isavar{AxP}\ \isavar{c}\ {\isasymLongrightarrow}\ \isaconst{gx{\isacharunderscore}{\kern0pt}zder}\ \isavar{Dn}\ \isavar{AxP}\ \isavar{P}\ \isavar{{\isasymGamma}}\ \isavar{c}}%
}%
\SNIP{Hybrids-Paper-Statements:thm:gxd-subs-0}{%
\isakeywordONE{thm}\isamarkupfalse%
\ gxd{\isacharunderscore}{\kern0pt}subs%
\isanewline%
}%
\SNIP{Hybrids-Paper-Statements:thm:gxd-subs-1}{%
\isa{\isavar{P}\ {\isasymC}{\isasymlbrakk}\isavar{{\isasymGamma}}\ {\isasymturnstile}\ \isavar{c}{\isasymrbrakk}\ {\isasymLongrightarrow}\ \isaconst{gx{\isacharunderscore}{\kern0pt}zder}\ \isavar{Dn}\ \isavar{AxP}\ \isavar{P}\ {\isacharparenleft}{\kern0pt}\isavar{M}\ {\isasymdownharpoonright}\ \isavar{{\isasymGamma}}{\isacharparenright}{\kern0pt}\ {\isacharparenleft}{\kern0pt}\isavar{M}\ {\isasymdownharpoonright}\ \isavar{c}{\isacharparenright}{\kern0pt}}%
}%
\SNIP{Hybrids-Paper-Statements:thm:gxwf-Eq-var-0}{%
\isakeywordONE{thm}\isamarkupfalse%
\ gxwf{\isacharunderscore}{\kern0pt}Eq{\isacharunderscore}{\kern0pt}var%
\isanewline%
}%
\SNIP{Hybrids-Paper-Statements:thm:gxwf-Eq-var-1}{%
\isa{\isaconst{zf{\isacharunderscore}{\kern0pt}syntax{\isachardot}{\kern0pt}zz{\isacharunderscore}{\kern0pt}xwf}\ {\isasymlbrace}\isaconst{roNot}{\isasymrbrace}\ {\isasymlbrace}\isaconst{roOr}{\isasymrbrace}\ {\isasymlbrace}\isaconst{roEq}{\isasymrbrace}\ {\isadigit{1}}{\isadigit{0}}\ {\isadigit{1}}{\isadigit{1}}\ \isavar{X}\ \isavar{ar}\ {\isacharparenleft}{\kern0pt}\isavar{a}\ \isactrlbold {\isacharequal}{\kern0pt}\ \isavar{b}{\isacharparenright}{\kern0pt}\ {\isasymLongrightarrow}\ {\isasymexists}\isabound{p}\ \isabound{q}{\isachardot}{\kern0pt}\ \isavar{a}\ {\isacharequal}{\kern0pt}\ \isaconst{trmVar}\ \isabound{p}\ {\isasymand}\ \isavar{b}\ {\isacharequal}{\kern0pt}\ \isaconst{trmVar}\ \isabound{q}}%
}%
\SNIP{Hybrids-Paper-Statements:thm:gxwf-binst-var-0}{%
\isakeywordONE{thm}\isamarkupfalse%
\ gxwf{\isacharunderscore}{\kern0pt}binst{\isacharunderscore}{\kern0pt}var%
\isanewline%
}%
\SNIP{Hybrids-Paper-Statements:thm:gxwf-binst-var-1}{%
\isa{{\isasymlbrakk}\isaconst{zf{\isacharunderscore}{\kern0pt}syntax{\isachardot}{\kern0pt}zz{\isacharunderscore}{\kern0pt}xwf}\ {\isasymlbrace}\isaconst{roNot}{\isasymrbrace}\ {\isasymlbrace}\isaconst{roOr}{\isasymrbrace}\ {\isasymlbrace}\isaconst{roEq}{\isasymrbrace}\ {\isadigit{1}}{\isadigit{0}}\ {\isadigit{1}}{\isadigit{1}}\ \isavar{X}\ \isavar{ar}\ \isavar{b}{\isacharsemicolon}{\kern0pt}\ \isaconst{zf{\isacharunderscore}{\kern0pt}syntax{\isachardot}{\kern0pt}zz{\isacharunderscore}{\kern0pt}xwf}\ {\isasymlbrace}\isaconst{roNot}{\isasymrbrace}\ {\isasymlbrace}\isaconst{roOr}{\isasymrbrace}\ {\isasymlbrace}\isaconst{roEq}{\isasymrbrace}\ {\isadigit{1}}{\isadigit{0}}\ {\isadigit{1}}{\isadigit{1}}\ \isavar{X}\ \isavar{ar}\ {\isacharparenleft}{\kern0pt}\isaconst{binst}\ \isavar{a}\ \isavar{b}{\isacharparenright}{\kern0pt}{\isasymrbrakk}\ {\isasymLongrightarrow}\ {\isasymexists}\isabound{q}{\isachardot}{\kern0pt}\ \isaconst{binst}\ \isavar{a}\ \isavar{b}\ {\isacharequal}{\kern0pt}\ \isaconst{binst}\ {\isacharparenleft}{\kern0pt}\isaconst{trmVar}\ \isabound{q}{\isacharparenright}{\kern0pt}\ \isavar{b}}%
}%
\SNIP{Hybrids-Paper-Statements:thm:gxwf-empty-0}{%
\isakeywordONE{thm}\isamarkupfalse%
\ gxwf{\isacharunderscore}{\kern0pt}empty%
\isanewline%
}%
\SNIP{Hybrids-Paper-Statements:thm:gxwf-empty-1}{%
\isa{\isaconst{zf{\isacharunderscore}{\kern0pt}syntax{\isachardot}{\kern0pt}zz{\isacharunderscore}{\kern0pt}xwf}\ {\isasymlbrace}\isaconst{roNot}{\isasymrbrace}\ {\isasymlbrace}\isaconst{roOr}{\isasymrbrace}\ {\isasymlbrace}\isaconst{roEq}{\isasymrbrace}\ {\isadigit{1}}{\isadigit{0}}\ {\isadigit{1}}{\isadigit{1}}\ {\isacharbraceleft}{\kern0pt}{\isacharbraceright}{\kern0pt}\ \isavar{ar}\ {\isacharequal}{\kern0pt}\ \isaconst{zf{\isacharunderscore}{\kern0pt}syntax{\isachardot}{\kern0pt}zz{\isacharunderscore}{\kern0pt}zwf}\ {\isasymlbrace}\isaconst{roNot}{\isasymrbrace}\ {\isasymlbrace}\isaconst{roOr}{\isasymrbrace}\ {\isasymlbrace}\isaconst{roEq}{\isasymrbrace}\ {\isadigit{1}}{\isadigit{0}}\ {\isadigit{1}}{\isadigit{1}}}%
}%
\SNIP{Hybrids-Paper-Statements:thm:gxwf-ren-D-0}{%
\isakeywordONE{thm}\isamarkupfalse%
\ gxwf{\isacharunderscore}{\kern0pt}ren{\isacharunderscore}{\kern0pt}D%
\isanewline%
}%
\SNIP{Hybrids-Paper-Statements:thm:gxwf-ren-D-1}{%
\isa{{\isasymlbrakk}{\isasymAnd}\isabound{i}{\isachardot}{\kern0pt}\ {\isasymexists}\isabound{q}{\isachardot}{\kern0pt}\ \isavar{{\isasymsigma}}\ \isabound{i}\ {\isacharequal}{\kern0pt}\ \isaconst{trmVar}\ \isabound{q}{\isacharsemicolon}{\kern0pt}\ \isaconst{zf{\isacharunderscore}{\kern0pt}syntax{\isachardot}{\kern0pt}zz{\isacharunderscore}{\kern0pt}xwf}\ {\isasymlbrace}\isaconst{roNot}{\isasymrbrace}\ {\isasymlbrace}\isaconst{roOr}{\isasymrbrace}\ {\isasymlbrace}\isaconst{roEq}{\isasymrbrace}\ {\isadigit{1}}{\isadigit{0}}\ {\isadigit{1}}{\isadigit{1}}\ \isavar{X}\ \isavar{ar}\ {\isacharparenleft}{\kern0pt}\isavar{{\isasymsigma}}\ {\isasymdownharpoonleft}\ \isavar{t}{\isacharparenright}{\kern0pt}{\isasymrbrakk}\ {\isasymLongrightarrow}\ \isaconst{zf{\isacharunderscore}{\kern0pt}syntax{\isachardot}{\kern0pt}zz{\isacharunderscore}{\kern0pt}xwf}\ {\isasymlbrace}\isaconst{roNot}{\isasymrbrace}\ {\isasymlbrace}\isaconst{roOr}{\isasymrbrace}\ {\isasymlbrace}\isaconst{roEq}{\isasymrbrace}\ {\isadigit{1}}{\isadigit{0}}\ {\isadigit{1}}{\isadigit{1}}\ \isavar{X}\ \isavar{ar}\ \isavar{t}}%
}%
\SNIP{Hybrids-Paper-Statements:thm:gxwf-rep-D-0}{%
\isakeywordONE{thm}\isamarkupfalse%
\ gxwf{\isacharunderscore}{\kern0pt}rep{\isacharunderscore}{\kern0pt}D%
\isanewline%
}%
\SNIP{Hybrids-Paper-Statements:thm:gxwf-rep-D-1}{%
\isa{\isaconst{zf{\isacharunderscore}{\kern0pt}syntax{\isachardot}{\kern0pt}zz{\isacharunderscore}{\kern0pt}xwf}\ {\isasymlbrace}\isaconst{roNot}{\isasymrbrace}\ {\isasymlbrace}\isaconst{roOr}{\isasymrbrace}\ {\isasymlbrace}\isaconst{roEq}{\isasymrbrace}\ {\isadigit{1}}{\isadigit{0}}\ {\isadigit{1}}{\isadigit{1}}\ \isavar{X}\ \isavar{ar}\ {\isacharparenleft}{\kern0pt}\isaconst{zf{\isacharunderscore}{\kern0pt}syntax{\isachardot}{\kern0pt}zf{\isacharunderscore}{\kern0pt}rep}\ {\isasymlbrace}\isaconst{roNot}{\isasymrbrace}\ {\isasymlbrace}\isaconst{roOr}{\isasymrbrace}\ {\isasymlbrace}\isaconst{roEq}{\isasymrbrace}\ {\isadigit{1}}{\isadigit{0}}\ {\isadigit{1}}{\isadigit{1}}\ \isavar{{\isasymphi}}{\isacharparenright}{\kern0pt}\ {\isasymLongrightarrow}\ \isaconst{zf{\isacharunderscore}{\kern0pt}syntax{\isachardot}{\kern0pt}zz{\isacharunderscore}{\kern0pt}xwf}\ {\isasymlbrace}\isaconst{roNot}{\isasymrbrace}\ {\isasymlbrace}\isaconst{roOr}{\isasymrbrace}\ {\isasymlbrace}\isaconst{roEq}{\isasymrbrace}\ {\isadigit{1}}{\isadigit{0}}\ {\isadigit{1}}{\isadigit{1}}\ \isavar{X}\ \isavar{ar}\ \isavar{{\isasymphi}}}%
}%
\SNIP{Hybrids-Paper-Statements:thm:gxwf-subf-var-0}{%
\isakeywordONE{thm}\isamarkupfalse%
\ gxwf{\isacharunderscore}{\kern0pt}subf{\isacharunderscore}{\kern0pt}var%
\isanewline%
}%
\SNIP{Hybrids-Paper-Statements:thm:gxwf-subf-var-1}{%
\isa{{\isasymlbrakk}\isaconst{zf{\isacharunderscore}{\kern0pt}syntax{\isachardot}{\kern0pt}zz{\isacharunderscore}{\kern0pt}xwf}\ {\isasymlbrace}\isaconst{roNot}{\isasymrbrace}\ {\isasymlbrace}\isaconst{roOr}{\isasymrbrace}\ {\isasymlbrace}\isaconst{roEq}{\isasymrbrace}\ {\isadigit{1}}{\isadigit{0}}\ {\isadigit{1}}{\isadigit{1}}\ \isavar{X}\ \isavar{ar}\ \isavar{b}{\isacharsemicolon}{\kern0pt}\ \isaconst{zf{\isacharunderscore}{\kern0pt}syntax{\isachardot}{\kern0pt}zz{\isacharunderscore}{\kern0pt}xwf}\ {\isasymlbrace}\isaconst{roNot}{\isasymrbrace}\ {\isasymlbrace}\isaconst{roOr}{\isasymrbrace}\ {\isasymlbrace}\isaconst{roEq}{\isasymrbrace}\ {\isadigit{1}}{\isadigit{0}}\ {\isadigit{1}}{\isadigit{1}}\ \isavar{X}\ \isavar{ar}\ {\isacharparenleft}{\kern0pt}\isavar{{\isasymsigma}}\ {\isasymdownharpoonleft}\ \isavar{b}{\isacharparenright}{\kern0pt}{\isacharsemicolon}{\kern0pt}\ \isaconst{free}\ \isavar{i}\ \isavar{b}{\isasymrbrakk}\ {\isasymLongrightarrow}\ {\isasymexists}\isabound{q}{\isachardot}{\kern0pt}\ \isavar{{\isasymsigma}}\ \isavar{i}\ {\isacharequal}{\kern0pt}\ \isaconst{trmVar}\ \isabound{q}}%
}%
\SNIP{Hybrids-Paper-Statements:thm:gz-derives-zder-0}{%
\isakeywordONE{thm}\isamarkupfalse%
\ gz{\isacharunderscore}{\kern0pt}derives{\isacharunderscore}{\kern0pt}zder%
\isanewline%
}%
\SNIP{Hybrids-Paper-Statements:thm:gz-derives-zder-1}{%
\isa{\isaconst{zf{\isacharunderscore}{\kern0pt}syntax{\isachardot}{\kern0pt}derives}\ {\isasymlbrace}\isaconst{roNot}{\isasymrbrace}\ {\isasymlbrace}\isaconst{roOr}{\isasymrbrace}\ {\isasymlbrace}\isaconst{roEq}{\isasymrbrace}\ {\isadigit{1}}{\isadigit{0}}\ {\isadigit{1}}{\isadigit{1}}\ \isavar{wac}\ \isavar{P}\ \isavar{{\isasymGamma}}\ \isavar{c}\ {\isasymLongrightarrow}\ \isaconst{gz{\isacharunderscore}{\kern0pt}zder}\ {\isacharparenleft}{\kern0pt}{\isasymlambda}{\isacharunderscore}{\kern0pt}{\isachardot}{\kern0pt}\ \isaconst{True}{\isacharparenright}{\kern0pt}\ {\isacharparenleft}{\kern0pt}{\isasymlambda}{\isacharunderscore}{\kern0pt}{\isachardot}{\kern0pt}\ \isaconst{True}{\isacharparenright}{\kern0pt}\ \isavar{wac}\ \isavar{P}\ \isavar{{\isasymGamma}}\ \isavar{c}}%
}%
\SNIP{Hybrids-Paper-Statements:thm:gz-valid-derives-zder-0}{%
\isakeywordONE{thm}\isamarkupfalse%
\ gz{\isacharunderscore}{\kern0pt}valid{\isacharunderscore}{\kern0pt}derives{\isacharunderscore}{\kern0pt}zder%
\isanewline%
}%
\SNIP{Hybrids-Paper-Statements:thm:gz-valid-derives-zder-1}{%
\isa{\isaconst{prf{\isacharunderscore}{\kern0pt}derives{\isachardot}{\kern0pt}valid}\ {\isacharparenleft}{\kern0pt}\isaconst{zf{\isacharunderscore}{\kern0pt}syntax{\isachardot}{\kern0pt}derives}\ {\isasymlbrace}\isaconst{roNot}{\isasymrbrace}\ {\isasymlbrace}\isaconst{roOr}{\isasymrbrace}\ {\isasymlbrace}\isaconst{roEq}{\isasymrbrace}\ {\isadigit{1}}{\isadigit{0}}\ {\isadigit{1}}{\isadigit{1}}\ \isavar{wac}{\isacharparenright}{\kern0pt}\ \isavar{P}\ {\isasymLongrightarrow}\ \isaconst{prf{\isacharunderscore}{\kern0pt}derives{\isachardot}{\kern0pt}valid}\ {\isacharparenleft}{\kern0pt}\isaconst{gz{\isacharunderscore}{\kern0pt}zder}\ {\isacharparenleft}{\kern0pt}{\isasymlambda}{\isacharunderscore}{\kern0pt}{\isachardot}{\kern0pt}\ \isaconst{True}{\isacharparenright}{\kern0pt}\ {\isacharparenleft}{\kern0pt}{\isasymlambda}{\isacharunderscore}{\kern0pt}{\isachardot}{\kern0pt}\ \isaconst{True}{\isacharparenright}{\kern0pt}\ \isavar{wac}{\isacharparenright}{\kern0pt}\ \isavar{P}}%
}%
\SNIP{Hybrids-Paper-Statements:thm:gz-zder-derives-0}{%
\isakeywordONE{thm}\isamarkupfalse%
\ gz{\isacharunderscore}{\kern0pt}zder{\isacharunderscore}{\kern0pt}derives%
\isanewline%
}%
\SNIP{Hybrids-Paper-Statements:thm:gz-zder-derives-1}{%
\isa{\isaconst{gz{\isacharunderscore}{\kern0pt}zder}\ \isavar{Dn}\ \isavar{Ax}\ \isavar{wac}\ \isavar{P}\ \isavar{{\isasymGamma}}\ \isavar{c}\ {\isasymLongrightarrow}\ \isaconst{zf{\isacharunderscore}{\kern0pt}syntax{\isachardot}{\kern0pt}derives}\ {\isasymlbrace}\isaconst{roNot}{\isasymrbrace}\ {\isasymlbrace}\isaconst{roOr}{\isasymrbrace}\ {\isasymlbrace}\isaconst{roEq}{\isasymrbrace}\ {\isadigit{1}}{\isadigit{0}}\ {\isadigit{1}}{\isadigit{1}}\ \isavar{wac}\ \isavar{P}\ \isavar{{\isasymGamma}}\ \isavar{c}}%
}%
\SNIP{Hybrids-Paper-Statements:thm:gz-zder-gx-0}{%
\isakeywordONE{thm}\isamarkupfalse%
\ gz{\isacharunderscore}{\kern0pt}zder{\isacharunderscore}{\kern0pt}gx%
\isanewline%
}%
\SNIP{Hybrids-Paper-Statements:thm:gz-zder-gx-1}{%
\isa{\isaconst{gz{\isacharunderscore}{\kern0pt}zder}\ \isavar{Dn}\ \isavar{Ax}\ \isavar{wac}\ {\isacharequal}{\kern0pt}\ \isaconst{gx{\isacharunderscore}{\kern0pt}zder}\ \isavar{Dn}\ {\isacharparenleft}{\kern0pt}{\isasymlambda}\isabound{c}{\isachardot}{\kern0pt}\ \isaconst{zf{\isacharunderscore}{\kern0pt}syntax{\isachardot}{\kern0pt}zf{\isacharunderscore}{\kern0pt}axiom}\ {\isasymlbrace}\isaconst{roNot}{\isasymrbrace}\ {\isasymlbrace}\isaconst{roOr}{\isasymrbrace}\ {\isasymlbrace}\isaconst{roEq}{\isasymrbrace}\ {\isadigit{1}}{\isadigit{0}}\ {\isadigit{1}}{\isadigit{1}}\ \isavar{wac}\ \isabound{c}\ {\isasymand}\ \isavar{Ax}\ \isabound{c}{\isacharparenright}{\kern0pt}}%
}%
\SNIP{Hybrids-Paper-Statements:thm:gzcm-hf-fin-consistent-0}{%
\isakeywordONE{thm}\isamarkupfalse%
\ gzcm{\isacharunderscore}{\kern0pt}hf{\isacharunderscore}{\kern0pt}fin{\isacharunderscore}{\kern0pt}consistent%
\isanewline%
}%
\SNIP{Hybrids-Paper-Statements:thm:gzcm-hf-fin-consistent-1}{%
\isa{\isaconst{PInf}\ {\isasymnotin}\ \isavar{gp}\ {\isasymLongrightarrow}\ {\isasymnot}\ \isaconst{gzf{\isacharunderscore}{\kern0pt}ent}\ \isavar{gp}\ {\isacharbraceleft}{\kern0pt}{\isacharbar}{\kern0pt}{\isacharbar}{\kern0pt}{\isacharbraceright}{\kern0pt}\ {\isacharparenleft}{\kern0pt}\isactrlbold {\isadigit{0}}\ \isactrlbold {\isacharequal}{\kern0pt}\ \isactrlbold {\isadigit{1}}{\isacharparenright}{\kern0pt}}%
}%
\SNIP{Hybrids-Paper-Statements:thm:gzder-gx-0}{%
\isakeywordONE{thm}\isamarkupfalse%
\ gzder{\isacharunderscore}{\kern0pt}gx%
\isanewline%
}%
\SNIP{Hybrids-Paper-Statements:thm:gzder-gx-1}{%
\isa{\isaconst{zf{\isacharunderscore}{\kern0pt}syntax{\isachardot}{\kern0pt}derives}\ {\isasymlbrace}\isaconst{roNot}{\isasymrbrace}\ {\isasymlbrace}\isaconst{roOr}{\isasymrbrace}\ {\isasymlbrace}\isaconst{roEq}{\isasymrbrace}\ {\isadigit{1}}{\isadigit{0}}\ {\isadigit{1}}{\isadigit{1}}\ \isavar{wac}\ \isavar{P}\ \isavar{{\isasymGamma}}\ \isavar{c}\ {\isacharequal}{\kern0pt}\ \isaconst{gx{\isacharunderscore}{\kern0pt}zder}\ {\isacharparenleft}{\kern0pt}{\isasymlambda}{\isacharunderscore}{\kern0pt}{\isachardot}{\kern0pt}\ \isaconst{True}{\isacharparenright}{\kern0pt}\ {\isacharparenleft}{\kern0pt}\isaconst{zf{\isacharunderscore}{\kern0pt}syntax{\isachardot}{\kern0pt}zf{\isacharunderscore}{\kern0pt}axiom}\ {\isasymlbrace}\isaconst{roNot}{\isasymrbrace}\ {\isasymlbrace}\isaconst{roOr}{\isasymrbrace}\ {\isasymlbrace}\isaconst{roEq}{\isasymrbrace}\ {\isadigit{1}}{\isadigit{0}}\ {\isadigit{1}}{\isadigit{1}}\ \isavar{wac}{\isacharparenright}{\kern0pt}\ \isavar{P}\ \isavar{{\isasymGamma}}\ \isavar{c}}%
}%
\SNIP{Hybrids-Paper-Statements:thm:gzf-base-fin-consistent-0}{%
\isakeywordONE{thm}\isamarkupfalse%
\ gzf{\isacharunderscore}{\kern0pt}base{\isacharunderscore}{\kern0pt}fin{\isacharunderscore}{\kern0pt}consistent%
\isanewline%
}%
\SNIP{Hybrids-Paper-Statements:thm:gzf-base-fin-consistent-1}{%
\isa{{\isasymnot}\ \isaconst{gzf{\isacharunderscore}{\kern0pt}base{\isacharunderscore}{\kern0pt}fin{\isacharunderscore}{\kern0pt}ent}\ {\isacharbraceleft}{\kern0pt}{\isacharbar}{\kern0pt}{\isacharbar}{\kern0pt}{\isacharbraceright}{\kern0pt}\ {\isacharparenleft}{\kern0pt}\isactrlbold {\isadigit{0}}\ \isactrlbold {\isacharequal}{\kern0pt}\ \isactrlbold {\isadigit{1}}{\isacharparenright}{\kern0pt}}%
}%
\SNIP{Hybrids-Paper-Statements:thm:gzf-base-zf-embed-0}{%
\isakeywordONE{thm}\isamarkupfalse%
\ gzf{\isacharunderscore}{\kern0pt}base{\isacharunderscore}{\kern0pt}zf{\isacharunderscore}{\kern0pt}embed%
\isanewline%
}%
\SNIP{Hybrids-Paper-Statements:thm:gzf-base-zf-embed-1}{%
\isa{{\isasymlbrakk}\isaconst{prf{\isacharunderscore}{\kern0pt}derives{\isachardot}{\kern0pt}valid}\ {\isacharparenleft}{\kern0pt}\isaconst{zf{\isacharunderscore}{\kern0pt}syntax{\isachardot}{\kern0pt}derives}\ {\isasymlbrace}\isaconst{roNot}{\isasymrbrace}\ {\isasymlbrace}\isaconst{roOr}{\isasymrbrace}\ {\isasymlbrace}\isaconst{roEq}{\isasymrbrace}\ {\isadigit{1}}{\isadigit{0}}\ {\isadigit{1}}{\isadigit{1}}\ \isavar{wac}{\isacharparenright}{\kern0pt}\ \isavar{P}{\isacharsemicolon}{\kern0pt}\ \isaconst{zf{\isacharunderscore}{\kern0pt}syntax{\isachardot}{\kern0pt}zz{\isacharunderscore}{\kern0pt}zwf{\isacharunderscore}{\kern0pt}prf}\ {\isasymlbrace}\isaconst{roNot}{\isasymrbrace}\ {\isasymlbrace}\isaconst{roOr}{\isasymrbrace}\ {\isasymlbrace}\isaconst{roEq}{\isasymrbrace}\ {\isadigit{1}}{\isadigit{0}}\ {\isadigit{1}}{\isadigit{1}}\ \isavar{P}{\isacharsemicolon}{\kern0pt}\ \isavar{P}\ {\isasymC}{\isasymlbrakk}\isavar{{\isasymGamma}}\ {\isasymturnstile}\ \isavar{c}{\isasymrbrakk}{\isacharsemicolon}{\kern0pt}\ {\isasymAnd}\isabound{i}{\isachardot}{\kern0pt}\ \isaconst{free}\ \isabound{i}\ \isavar{{\isasymGamma}}\ {\isasymLongrightarrow}\ \isabound{i}\ {\isacharbar}{\kern0pt}{\isasymin}{\isacharbar}{\kern0pt}\ \isavar{X}{\isacharsemicolon}{\kern0pt}\ {\isasymAnd}\isabound{i}{\isachardot}{\kern0pt}\ \isaconst{free}\ \isabound{i}\ \isavar{c}\ {\isasymLongrightarrow}\ \isabound{i}\ {\isacharbar}{\kern0pt}{\isasymin}{\isacharbar}{\kern0pt}\ \isavar{X}{\isasymrbrakk}\ {\isasymLongrightarrow}\ \isaconst{gzf{\isacharunderscore}{\kern0pt}base{\isacharunderscore}{\kern0pt}ent}\ {\isacharparenleft}{\kern0pt}\isaconst{gset{\isacharunderscore}{\kern0pt}sigW{\isachardot}{\kern0pt}gzTh}\ \isaconst{gzS}\ \isavar{X}\ {\isacharbar}{\kern0pt}{\isasymunion}{\isacharbar}{\kern0pt}\ \isaconst{gset{\isacharunderscore}{\kern0pt}ops{\isachardot}{\kern0pt}gz{\isacharunderscore}{\kern0pt}tr}\ \isaconst{gzEq}\ \isaconst{gzMem}\ \isaconst{gzAll}\ {\isacharbar}{\kern0pt}{\isacharbackquote}{\kern0pt}{\isacharbar}{\kern0pt}\ \isavar{{\isasymGamma}}{\isacharparenright}{\kern0pt}\ {\isacharparenleft}{\kern0pt}\isaconst{gset{\isacharunderscore}{\kern0pt}ops{\isachardot}{\kern0pt}gz{\isacharunderscore}{\kern0pt}tr}\ \isaconst{gzEq}\ \isaconst{gzMem}\ \isaconst{gzAll}\ \isavar{c}{\isacharparenright}{\kern0pt}}%
}%
\SNIP{Hybrids-Paper-Statements:thm:gzf-bati-0}{%
\isakeywordONE{thm}\isamarkupfalse%
\ gzf{\isacharunderscore}{\kern0pt}bati%
\isanewline%
}%
\SNIP{Hybrids-Paper-Statements:thm:gzf-bati-1}{%
\isa{\isaconst{gsetW{\isacharunderscore}{\kern0pt}bati}\ \isaconst{gzS}\ \isaconst{gzEq}\ \isaconst{gzMem}\ \isaconst{gzAll}\ {\isacharparenleft}{\kern0pt}\isaconst{wftx}\ \isaconst{gzE}{\isacharparenright}{\kern0pt}\ {\isacharparenleft}{\kern0pt}\isaconst{hstepx}\ \isaconst{gzE}{\isacharparenright}{\kern0pt}\ {\isacharparenleft}{\kern0pt}\isaconst{gzf{\isacharunderscore}{\kern0pt}ent}\ \isavar{gp}{\isacharparenright}{\kern0pt}}%
}%
\SNIP{Hybrids-Paper-Statements:thm:gzf-conv-0}{%
\isakeywordONE{thm}\isamarkupfalse%
\ gzf{\isacharunderscore}{\kern0pt}conv%
\isanewline%
}%
\SNIP{Hybrids-Paper-Statements:thm:gzf-conv-1}{%
\isa{\isaconst{gsetW{\isacharunderscore}{\kern0pt}conv}\ \isaconst{gzS}\ \isaconst{gzEq}\ \isaconst{gzMem}\ \isaconst{gzAll}\ {\isacharparenleft}{\kern0pt}\isaconst{wftx}\ \isaconst{gzE}{\isacharparenright}{\kern0pt}\ {\isacharparenleft}{\kern0pt}\isaconst{hstepx}\ \isaconst{gzE}{\isacharparenright}{\kern0pt}\ {\isacharparenleft}{\kern0pt}\isaconst{gzf{\isacharunderscore}{\kern0pt}ent}\ \isavar{gp}{\isacharparenright}{\kern0pt}}%
}%
\SNIP{Hybrids-Paper-Statements:thm:gzf-empty-0}{%
\isakeywordONE{thm}\isamarkupfalse%
\ gzf{\isacharunderscore}{\kern0pt}empty%
\isanewline%
}%
\SNIP{Hybrids-Paper-Statements:thm:gzf-empty-1}{%
\isa{\isaconst{gsetW{\isacharunderscore}{\kern0pt}empty}\ \isaconst{gzS}\ \isaconst{gzEq}\ \isaconst{gzMem}\ \isaconst{gzAll}\ {\isacharparenleft}{\kern0pt}\isaconst{wftx}\ \isaconst{gzE}{\isacharparenright}{\kern0pt}\ {\isacharparenleft}{\kern0pt}\isaconst{hstepx}\ \isaconst{gzE}{\isacharparenright}{\kern0pt}\ {\isacharparenleft}{\kern0pt}\isaconst{gzf{\isacharunderscore}{\kern0pt}ent}\ \isavar{gp}{\isacharparenright}{\kern0pt}\ \isaconst{gzEmp}}%
}%
\SNIP{Hybrids-Paper-Statements:thm:gzf-ext-0}{%
\isakeywordONE{thm}\isamarkupfalse%
\ gzf{\isacharunderscore}{\kern0pt}ext%
\isanewline%
}%
\SNIP{Hybrids-Paper-Statements:thm:gzf-ext-1}{%
\isa{\isaconst{gsetW{\isacharunderscore}{\kern0pt}ext}\ \isaconst{gzS}\ \isaconst{gzEq}\ \isaconst{gzMem}\ \isaconst{gzAll}\ {\isacharparenleft}{\kern0pt}\isaconst{wftx}\ \isaconst{gzE}{\isacharparenright}{\kern0pt}\ {\isacharparenleft}{\kern0pt}\isaconst{hstepx}\ \isaconst{gzE}{\isacharparenright}{\kern0pt}\ {\isacharparenleft}{\kern0pt}\isaconst{gzf{\isacharunderscore}{\kern0pt}ent}\ \isavar{gp}{\isacharparenright}{\kern0pt}}%
}%
\SNIP{Hybrids-Paper-Statements:thm:gzf-full-fin-consistent-0}{%
\isakeywordONE{thm}\isamarkupfalse%
\ gzf{\isacharunderscore}{\kern0pt}full{\isacharunderscore}{\kern0pt}fin{\isacharunderscore}{\kern0pt}consistent%
\isanewline%
}%
\SNIP{Hybrids-Paper-Statements:thm:gzf-full-fin-consistent-1}{%
\isa{{\isasymnot}\ \isaconst{gzf{\isacharunderscore}{\kern0pt}full{\isacharunderscore}{\kern0pt}fin{\isacharunderscore}{\kern0pt}ent}\ {\isacharbraceleft}{\kern0pt}{\isacharbar}{\kern0pt}{\isacharbar}{\kern0pt}{\isacharbraceright}{\kern0pt}\ {\isacharparenleft}{\kern0pt}\isactrlbold {\isadigit{0}}\ \isactrlbold {\isacharequal}{\kern0pt}\ \isactrlbold {\isadigit{1}}{\isacharparenright}{\kern0pt}}%
}%
\SNIP{Hybrids-Paper-Statements:thm:gzf-full-fin-recs-consistent-0}{%
\isakeywordONE{thm}\isamarkupfalse%
\ gzf{\isacharunderscore}{\kern0pt}full{\isacharunderscore}{\kern0pt}fin{\isacharunderscore}{\kern0pt}recs{\isacharunderscore}{\kern0pt}consistent%
\isanewline%
}%
\SNIP{Hybrids-Paper-Statements:thm:gzf-full-fin-recs-consistent-1}{%
\isa{{\isasymnot}\ \isaconst{gzf{\isacharunderscore}{\kern0pt}ent}\ {\isacharparenleft}{\kern0pt}\isaconst{gzf{\isacharunderscore}{\kern0pt}full{\isacharunderscore}{\kern0pt}fin}\ {\isasymunion}\ {\isacharbraceleft}{\kern0pt}\isaconst{PRecS}{\isacharbraceright}{\kern0pt}{\isacharparenright}{\kern0pt}\ {\isacharbraceleft}{\kern0pt}{\isacharbar}{\kern0pt}{\isacharbar}{\kern0pt}{\isacharbraceright}{\kern0pt}\ {\isacharparenleft}{\kern0pt}\isactrlbold {\isadigit{0}}\ \isactrlbold {\isacharequal}{\kern0pt}\ \isactrlbold {\isadigit{1}}{\isacharparenright}{\kern0pt}}%
}%
\SNIP{Hybrids-Paper-Statements:thm:gzf-full-zf-embed-0}{%
\isakeywordONE{thm}\isamarkupfalse%
\ gzf{\isacharunderscore}{\kern0pt}full{\isacharunderscore}{\kern0pt}zf{\isacharunderscore}{\kern0pt}embed%
\isanewline%
}%
\SNIP{Hybrids-Paper-Statements:thm:gzf-full-zf-embed-1}{%
\isa{{\isasymlbrakk}\isaconst{prf{\isacharunderscore}{\kern0pt}derives{\isachardot}{\kern0pt}valid}\ {\isacharparenleft}{\kern0pt}\isaconst{zf{\isacharunderscore}{\kern0pt}syntax{\isachardot}{\kern0pt}derives}\ {\isasymlbrace}\isaconst{roNot}{\isasymrbrace}\ {\isasymlbrace}\isaconst{roOr}{\isasymrbrace}\ {\isasymlbrace}\isaconst{roEq}{\isasymrbrace}\ {\isadigit{1}}{\isadigit{0}}\ {\isadigit{1}}{\isadigit{1}}\ \isavar{wac}{\isacharparenright}{\kern0pt}\ \isavar{P}{\isacharsemicolon}{\kern0pt}\ \isaconst{zf{\isacharunderscore}{\kern0pt}syntax{\isachardot}{\kern0pt}zz{\isacharunderscore}{\kern0pt}zwf{\isacharunderscore}{\kern0pt}prf}\ {\isasymlbrace}\isaconst{roNot}{\isasymrbrace}\ {\isasymlbrace}\isaconst{roOr}{\isasymrbrace}\ {\isasymlbrace}\isaconst{roEq}{\isasymrbrace}\ {\isadigit{1}}{\isadigit{0}}\ {\isadigit{1}}{\isadigit{1}}\ \isavar{P}{\isacharsemicolon}{\kern0pt}\ \isavar{P}\ {\isasymC}{\isasymlbrakk}\isavar{{\isasymGamma}}\ {\isasymturnstile}\ \isavar{c}{\isasymrbrakk}{\isacharsemicolon}{\kern0pt}\ {\isasymAnd}\isabound{i}{\isachardot}{\kern0pt}\ \isaconst{free}\ \isabound{i}\ \isavar{{\isasymGamma}}\ {\isasymLongrightarrow}\ \isabound{i}\ {\isacharbar}{\kern0pt}{\isasymin}{\isacharbar}{\kern0pt}\ \isavar{X}{\isacharsemicolon}{\kern0pt}\ {\isasymAnd}\isabound{i}{\isachardot}{\kern0pt}\ \isaconst{free}\ \isabound{i}\ \isavar{c}\ {\isasymLongrightarrow}\ \isabound{i}\ {\isacharbar}{\kern0pt}{\isasymin}{\isacharbar}{\kern0pt}\ \isavar{X}{\isasymrbrakk}\ {\isasymLongrightarrow}\ \isaconst{gzf{\isacharunderscore}{\kern0pt}full{\isacharunderscore}{\kern0pt}ent}\ {\isacharparenleft}{\kern0pt}\isaconst{gset{\isacharunderscore}{\kern0pt}sigW{\isachardot}{\kern0pt}gzTh}\ \isaconst{gzS}\ \isavar{X}\ {\isacharbar}{\kern0pt}{\isasymunion}{\isacharbar}{\kern0pt}\ \isaconst{gset{\isacharunderscore}{\kern0pt}ops{\isachardot}{\kern0pt}gz{\isacharunderscore}{\kern0pt}tr}\ \isaconst{gzEq}\ \isaconst{gzMem}\ \isaconst{gzAll}\ {\isacharbar}{\kern0pt}{\isacharbackquote}{\kern0pt}{\isacharbar}{\kern0pt}\ \isavar{{\isasymGamma}}{\isacharparenright}{\kern0pt}\ {\isacharparenleft}{\kern0pt}\isaconst{gset{\isacharunderscore}{\kern0pt}ops{\isachardot}{\kern0pt}gz{\isacharunderscore}{\kern0pt}tr}\ \isaconst{gzEq}\ \isaconst{gzMem}\ \isaconst{gzAll}\ \isavar{c}{\isacharparenright}{\kern0pt}}%
}%
\SNIP{Hybrids-Paper-Statements:thm:gzf-gx-consistency-transfer-0}{%
\isakeywordONE{thm}\isamarkupfalse%
\ gzf{\isacharunderscore}{\kern0pt}gx{\isacharunderscore}{\kern0pt}consistency{\isacharunderscore}{\kern0pt}transfer%
\isanewline%
}%
\SNIP{Hybrids-Paper-Statements:thm:gzf-gx-consistency-transfer-1}{%
\isa{{\isasymlbrakk}\isaconst{PSati}\ {\isasymin}\ \isavar{gp}{\isacharsemicolon}{\kern0pt}\ \isaconst{PInf}\ {\isasymin}\ \isavar{gp}{\isacharsemicolon}{\kern0pt}\ {\isasymAnd}\isabound{op}\ \isabound{ts}\ \isabound{g}{\isachardot}{\kern0pt}\ {\isasymlbrakk}\isabound{op}\ {\isasymin}\ \isavar{xops}{\isacharsemicolon}{\kern0pt}\ \isaconst{length}\ \isabound{ts}\ {\isacharequal}{\kern0pt}\ \isavar{xar}\ \isabound{op}{\isasymrbrakk}\ {\isasymLongrightarrow}\ \isabound{g}\ {\isasymdownharpoonleft}\ \isavar{XA}\ \isabound{op}\ \isabound{ts}\ {\isacharequal}{\kern0pt}\ \isavar{XA}\ \isabound{op}\ {\isacharparenleft}{\kern0pt}\isaconst{map}\ {\isacharparenleft}{\kern0pt}\isaconst{trm{\isacharunderscore}{\kern0pt}subf}\ \isabound{g}{\isacharparenright}{\kern0pt}\ \isabound{ts}{\isacharparenright}{\kern0pt}{\isacharsemicolon}{\kern0pt}\ {\isasymAnd}\isabound{op}\ \isabound{ts}{\isachardot}{\kern0pt}\ {\isasymlbrakk}\isabound{op}\ {\isasymin}\ \isavar{xops}{\isacharsemicolon}{\kern0pt}\ \isaconst{length}\ \isabound{ts}\ {\isacharequal}{\kern0pt}\ \isavar{xar}\ \isabound{op}{\isacharsemicolon}{\kern0pt}\ {\isasymAnd}\isabound{t}{\isachardot}{\kern0pt}\ \isabound{t}\ {\isasymin}\ \isaconst{set}\ \isabound{ts}\ {\isasymLongrightarrow}\ \isaconst{wftx}\ \isaconst{gzE}\ \isabound{t}{\isasymrbrakk}\ {\isasymLongrightarrow}\ \isaconst{wftx}\ \isaconst{gzE}\ {\isacharparenleft}{\kern0pt}\isavar{XA}\ \isabound{op}\ \isabound{ts}{\isacharparenright}{\kern0pt}{\isacharsemicolon}{\kern0pt}\ {\isasymAnd}\isabound{op}\ \isabound{ts}\ \isabound{i}{\isachardot}{\kern0pt}\ {\isasymlbrakk}\isabound{op}\ {\isasymin}\ \isavar{xops}{\isacharsemicolon}{\kern0pt}\ \isaconst{length}\ \isabound{ts}\ {\isacharequal}{\kern0pt}\ \isavar{xar}\ \isabound{op}{\isacharsemicolon}{\kern0pt}\ \isaconst{free}\ \isabound{i}\ {\isacharparenleft}{\kern0pt}\isavar{XA}\ \isabound{op}\ \isabound{ts}{\isacharparenright}{\kern0pt}{\isasymrbrakk}\ {\isasymLongrightarrow}\ {\isasymexists}\isabound{t}{\isasymin}\isaconst{set}\ \isabound{ts}{\isachardot}{\kern0pt}\ \isaconst{free}\ \isabound{i}\ \isabound{t}{\isacharsemicolon}{\kern0pt}\ {\isasymAnd}\isabound{{\isasymDelta}}\ \isabound{op}\ \isabound{ts}{\isachardot}{\kern0pt}\ {\isasymlbrakk}\isaconst{wfcW}\ {\isacharparenleft}{\kern0pt}\isaconst{wftx}\ \isaconst{gzE}{\isacharparenright}{\kern0pt}\ \isabound{{\isasymDelta}}{\isacharsemicolon}{\kern0pt}\ \isabound{op}\ {\isasymin}\ \isavar{xops}{\isacharsemicolon}{\kern0pt}\ \isaconst{length}\ \isabound{ts}\ {\isacharequal}{\kern0pt}\ \isavar{xar}\ \isabound{op}{\isacharsemicolon}{\kern0pt}\ {\isasymAnd}\isabound{t}{\isachardot}{\kern0pt}\ \isabound{t}\ {\isasymin}\ \isaconst{set}\ \isabound{ts}\ {\isasymLongrightarrow}\ \isaconst{gzf{\isacharunderscore}{\kern0pt}ent}\ \isavar{gp}\ \isabound{{\isasymDelta}}\ {\isacharparenleft}{\kern0pt}\isaconst{gzS}\ \isabound{t}{\isacharparenright}{\kern0pt}{\isasymrbrakk}\ {\isasymLongrightarrow}\ \isaconst{gzf{\isacharunderscore}{\kern0pt}ent}\ \isavar{gp}\ \isabound{{\isasymDelta}}\ {\isacharparenleft}{\kern0pt}\isavar{XA}\ \isabound{op}\ \isabound{ts}\ \isactrlbold B{\isacharparenright}{\kern0pt}{\isacharsemicolon}{\kern0pt}\ {\isasymAnd}\isabound{c{\isacharprime}{\kern0pt}}\ \isabound{{\isasymGamma}{\isacharprime}{\kern0pt}}\ \isabound{X{\isacharprime}{\kern0pt}}{\isachardot}{\kern0pt}\ {\isasymlbrakk}\isavar{AxE}\ \isabound{c{\isacharprime}{\kern0pt}}{\isacharsemicolon}{\kern0pt}\ \isaconst{zf{\isacharunderscore}{\kern0pt}syntax{\isachardot}{\kern0pt}zz{\isacharunderscore}{\kern0pt}xwf}\ {\isasymlbrace}\isaconst{roNot}{\isasymrbrace}\ {\isasymlbrace}\isaconst{roOr}{\isasymrbrace}\ {\isasymlbrace}\isaconst{roEq}{\isasymrbrace}\ {\isadigit{1}}{\isadigit{0}}\ {\isadigit{1}}{\isadigit{1}}\ \isavar{xops}\ \isavar{xar}\ \isabound{c{\isacharprime}{\kern0pt}}{\isacharsemicolon}{\kern0pt}\ {\isasymAnd}\isabound{i}{\isachardot}{\kern0pt}\ \isaconst{free}\ \isabound{i}\ \isabound{{\isasymGamma}{\isacharprime}{\kern0pt}}\ {\isasymLongrightarrow}\ \isabound{i}\ {\isacharbar}{\kern0pt}{\isasymin}{\isacharbar}{\kern0pt}\ \isabound{X{\isacharprime}{\kern0pt}}{\isacharsemicolon}{\kern0pt}\ {\isasymAnd}\isabound{i}{\isachardot}{\kern0pt}\ \isaconst{free}\ \isabound{i}\ \isabound{c{\isacharprime}{\kern0pt}}\ {\isasymLongrightarrow}\ \isabound{i}\ {\isacharbar}{\kern0pt}{\isasymin}{\isacharbar}{\kern0pt}\ \isabound{X{\isacharprime}{\kern0pt}}{\isasymrbrakk}\ {\isasymLongrightarrow}\ \isaconst{gzf{\isacharunderscore}{\kern0pt}ent}\ \isavar{gp}\ {\isacharparenleft}{\kern0pt}\isaconst{gset{\isacharunderscore}{\kern0pt}sigW{\isachardot}{\kern0pt}gzTh}\ \isaconst{gzS}\ \isabound{X{\isacharprime}{\kern0pt}}\ {\isacharbar}{\kern0pt}{\isasymunion}{\isacharbar}{\kern0pt}\ \isaconst{gset{\isacharunderscore}{\kern0pt}ops{\isachardot}{\kern0pt}gx{\isacharunderscore}{\kern0pt}tr}\ \isaconst{gzEq}\ \isaconst{gzMem}\ \isaconst{gzAll}\ \isavar{xops}\ \isavar{xar}\ \isavar{XA}\ {\isacharbar}{\kern0pt}{\isacharbackquote}{\kern0pt}{\isacharbar}{\kern0pt}\ \isabound{{\isasymGamma}{\isacharprime}{\kern0pt}}{\isacharparenright}{\kern0pt}\ {\isacharparenleft}{\kern0pt}\isaconst{gset{\isacharunderscore}{\kern0pt}ops{\isachardot}{\kern0pt}gx{\isacharunderscore}{\kern0pt}tr}\ \isaconst{gzEq}\ \isaconst{gzMem}\ \isaconst{gzAll}\ \isavar{xops}\ \isavar{xar}\ \isavar{XA}\ \isabound{c{\isacharprime}{\kern0pt}}{\isacharparenright}{\kern0pt}{\isacharsemicolon}{\kern0pt}\ \isaconst{prf{\isacharunderscore}{\kern0pt}derives{\isachardot}{\kern0pt}valid}\ {\isacharparenleft}{\kern0pt}\isaconst{gx{\isacharunderscore}{\kern0pt}zder}\ {\isacharparenleft}{\kern0pt}{\isasymlambda}{\isacharunderscore}{\kern0pt}{\isachardot}{\kern0pt}\ \isaconst{True}{\isacharparenright}{\kern0pt}\ {\isacharparenleft}{\kern0pt}{\isasymlambda}\isabound{c}{\isachardot}{\kern0pt}\ \isaconst{zf{\isacharunderscore}{\kern0pt}syntax{\isachardot}{\kern0pt}zf{\isacharunderscore}{\kern0pt}axiom}\ {\isasymlbrace}\isaconst{roNot}{\isasymrbrace}\ {\isasymlbrace}\isaconst{roOr}{\isasymrbrace}\ {\isasymlbrace}\isaconst{roEq}{\isasymrbrace}\ {\isadigit{1}}{\isadigit{0}}\ {\isadigit{1}}{\isadigit{1}}\ \isavar{wac}\ \isabound{c}\ {\isasymor}\ \isavar{AxE}\ \isabound{c}{\isacharparenright}{\kern0pt}{\isacharparenright}{\kern0pt}\ \isavar{P}{\isacharsemicolon}{\kern0pt}\ \isaconst{zf{\isacharunderscore}{\kern0pt}syntax{\isachardot}{\kern0pt}zz{\isacharunderscore}{\kern0pt}xwf{\isacharunderscore}{\kern0pt}prf}\ {\isasymlbrace}\isaconst{roNot}{\isasymrbrace}\ {\isasymlbrace}\isaconst{roOr}{\isasymrbrace}\ {\isasymlbrace}\isaconst{roEq}{\isasymrbrace}\ {\isadigit{1}}{\isadigit{0}}\ {\isadigit{1}}{\isadigit{1}}\ \isavar{xops}\ \isavar{xar}\ \isavar{P}{\isacharsemicolon}{\kern0pt}\ \isavar{P}\ {\isasymC}{\isasymlbrakk}{\isacharbraceleft}{\kern0pt}{\isacharbar}{\kern0pt}{\isacharbar}{\kern0pt}{\isacharbraceright}{\kern0pt}\ {\isasymturnstile}\ \isactrlbold {\isasymnot}\isactrlbold v\isactrlsub {\isadigit{0}}\ \isactrlbold {\isacharequal}{\kern0pt}\ \isactrlbold v\isactrlsub {\isadigit{0}}{\isasymrbrakk}{\isasymrbrakk}\ {\isasymLongrightarrow}\ \isaconst{gzf{\isacharunderscore}{\kern0pt}ent}\ \isavar{gp}\ {\isacharbraceleft}{\kern0pt}{\isacharbar}{\kern0pt}{\isacharbar}{\kern0pt}{\isacharbraceright}{\kern0pt}\ {\isacharparenleft}{\kern0pt}\isactrlbold {\isadigit{0}}\ \isactrlbold {\isacharequal}{\kern0pt}\ \isactrlbold {\isadigit{1}}{\isacharparenright}{\kern0pt}}%
}%
\SNIP{Hybrids-Paper-Statements:thm:gzf-gx-embed-0}{%
\isakeywordONE{thm}\isamarkupfalse%
\ gzf{\isacharunderscore}{\kern0pt}gx{\isacharunderscore}{\kern0pt}embed%
\isanewline%
}%
\SNIP{Hybrids-Paper-Statements:thm:gzf-gx-embed-1}{%
\isa{{\isasymlbrakk}\isaconst{PSati}\ {\isasymin}\ \isavar{gp}{\isacharsemicolon}{\kern0pt}\ \isaconst{PInf}\ {\isasymin}\ \isavar{gp}{\isacharsemicolon}{\kern0pt}\ {\isasymAnd}\isabound{op}\ \isabound{ts}\ \isabound{g}{\isachardot}{\kern0pt}\ {\isasymlbrakk}\isabound{op}\ {\isasymin}\ \isavar{xops}{\isacharsemicolon}{\kern0pt}\ \isaconst{length}\ \isabound{ts}\ {\isacharequal}{\kern0pt}\ \isavar{xar}\ \isabound{op}{\isasymrbrakk}\ {\isasymLongrightarrow}\ \isabound{g}\ {\isasymdownharpoonleft}\ \isavar{XA}\ \isabound{op}\ \isabound{ts}\ {\isacharequal}{\kern0pt}\ \isavar{XA}\ \isabound{op}\ {\isacharparenleft}{\kern0pt}\isaconst{map}\ {\isacharparenleft}{\kern0pt}\isaconst{trm{\isacharunderscore}{\kern0pt}subf}\ \isabound{g}{\isacharparenright}{\kern0pt}\ \isabound{ts}{\isacharparenright}{\kern0pt}{\isacharsemicolon}{\kern0pt}\ {\isasymAnd}\isabound{op}\ \isabound{ts}{\isachardot}{\kern0pt}\ {\isasymlbrakk}\isabound{op}\ {\isasymin}\ \isavar{xops}{\isacharsemicolon}{\kern0pt}\ \isaconst{length}\ \isabound{ts}\ {\isacharequal}{\kern0pt}\ \isavar{xar}\ \isabound{op}{\isacharsemicolon}{\kern0pt}\ {\isasymAnd}\isabound{t}{\isachardot}{\kern0pt}\ \isabound{t}\ {\isasymin}\ \isaconst{set}\ \isabound{ts}\ {\isasymLongrightarrow}\ \isaconst{wftx}\ \isaconst{gzE}\ \isabound{t}{\isasymrbrakk}\ {\isasymLongrightarrow}\ \isaconst{wftx}\ \isaconst{gzE}\ {\isacharparenleft}{\kern0pt}\isavar{XA}\ \isabound{op}\ \isabound{ts}{\isacharparenright}{\kern0pt}{\isacharsemicolon}{\kern0pt}\ {\isasymAnd}\isabound{op}\ \isabound{ts}\ \isabound{i}{\isachardot}{\kern0pt}\ {\isasymlbrakk}\isabound{op}\ {\isasymin}\ \isavar{xops}{\isacharsemicolon}{\kern0pt}\ \isaconst{length}\ \isabound{ts}\ {\isacharequal}{\kern0pt}\ \isavar{xar}\ \isabound{op}{\isacharsemicolon}{\kern0pt}\ \isaconst{free}\ \isabound{i}\ {\isacharparenleft}{\kern0pt}\isavar{XA}\ \isabound{op}\ \isabound{ts}{\isacharparenright}{\kern0pt}{\isasymrbrakk}\ {\isasymLongrightarrow}\ {\isasymexists}\isabound{t}{\isasymin}\isaconst{set}\ \isabound{ts}{\isachardot}{\kern0pt}\ \isaconst{free}\ \isabound{i}\ \isabound{t}{\isacharsemicolon}{\kern0pt}\ {\isasymAnd}\isabound{{\isasymDelta}}\ \isabound{op}\ \isabound{ts}{\isachardot}{\kern0pt}\ {\isasymlbrakk}\isaconst{wfcW}\ {\isacharparenleft}{\kern0pt}\isaconst{wftx}\ \isaconst{gzE}{\isacharparenright}{\kern0pt}\ \isabound{{\isasymDelta}}{\isacharsemicolon}{\kern0pt}\ \isabound{op}\ {\isasymin}\ \isavar{xops}{\isacharsemicolon}{\kern0pt}\ \isaconst{length}\ \isabound{ts}\ {\isacharequal}{\kern0pt}\ \isavar{xar}\ \isabound{op}{\isacharsemicolon}{\kern0pt}\ {\isasymAnd}\isabound{t}{\isachardot}{\kern0pt}\ \isabound{t}\ {\isasymin}\ \isaconst{set}\ \isabound{ts}\ {\isasymLongrightarrow}\ \isaconst{gzf{\isacharunderscore}{\kern0pt}ent}\ \isavar{gp}\ \isabound{{\isasymDelta}}\ {\isacharparenleft}{\kern0pt}\isaconst{gzS}\ \isabound{t}{\isacharparenright}{\kern0pt}{\isasymrbrakk}\ {\isasymLongrightarrow}\ \isaconst{gzf{\isacharunderscore}{\kern0pt}ent}\ \isavar{gp}\ \isabound{{\isasymDelta}}\ {\isacharparenleft}{\kern0pt}\isavar{XA}\ \isabound{op}\ \isabound{ts}\ \isactrlbold B{\isacharparenright}{\kern0pt}{\isacharsemicolon}{\kern0pt}\ {\isasymAnd}\isabound{c{\isacharprime}{\kern0pt}}\ \isabound{{\isasymGamma}{\isacharprime}{\kern0pt}}\ \isabound{X{\isacharprime}{\kern0pt}}{\isachardot}{\kern0pt}\ {\isasymlbrakk}\isavar{AxE}\ \isabound{c{\isacharprime}{\kern0pt}}{\isacharsemicolon}{\kern0pt}\ \isaconst{zf{\isacharunderscore}{\kern0pt}syntax{\isachardot}{\kern0pt}zz{\isacharunderscore}{\kern0pt}xwf}\ {\isasymlbrace}\isaconst{roNot}{\isasymrbrace}\ {\isasymlbrace}\isaconst{roOr}{\isasymrbrace}\ {\isasymlbrace}\isaconst{roEq}{\isasymrbrace}\ {\isadigit{1}}{\isadigit{0}}\ {\isadigit{1}}{\isadigit{1}}\ \isavar{xops}\ \isavar{xar}\ \isabound{c{\isacharprime}{\kern0pt}}{\isacharsemicolon}{\kern0pt}\ {\isasymAnd}\isabound{i}{\isachardot}{\kern0pt}\ \isaconst{free}\ \isabound{i}\ \isabound{{\isasymGamma}{\isacharprime}{\kern0pt}}\ {\isasymLongrightarrow}\ \isabound{i}\ {\isacharbar}{\kern0pt}{\isasymin}{\isacharbar}{\kern0pt}\ \isabound{X{\isacharprime}{\kern0pt}}{\isacharsemicolon}{\kern0pt}\ {\isasymAnd}\isabound{i}{\isachardot}{\kern0pt}\ \isaconst{free}\ \isabound{i}\ \isabound{c{\isacharprime}{\kern0pt}}\ {\isasymLongrightarrow}\ \isabound{i}\ {\isacharbar}{\kern0pt}{\isasymin}{\isacharbar}{\kern0pt}\ \isabound{X{\isacharprime}{\kern0pt}}{\isasymrbrakk}\ {\isasymLongrightarrow}\ \isaconst{gzf{\isacharunderscore}{\kern0pt}ent}\ \isavar{gp}\ {\isacharparenleft}{\kern0pt}\isaconst{gset{\isacharunderscore}{\kern0pt}sigW{\isachardot}{\kern0pt}gzTh}\ \isaconst{gzS}\ \isabound{X{\isacharprime}{\kern0pt}}\ {\isacharbar}{\kern0pt}{\isasymunion}{\isacharbar}{\kern0pt}\ \isaconst{gset{\isacharunderscore}{\kern0pt}ops{\isachardot}{\kern0pt}gx{\isacharunderscore}{\kern0pt}tr}\ \isaconst{gzEq}\ \isaconst{gzMem}\ \isaconst{gzAll}\ \isavar{xops}\ \isavar{xar}\ \isavar{XA}\ {\isacharbar}{\kern0pt}{\isacharbackquote}{\kern0pt}{\isacharbar}{\kern0pt}\ \isabound{{\isasymGamma}{\isacharprime}{\kern0pt}}{\isacharparenright}{\kern0pt}\ {\isacharparenleft}{\kern0pt}\isaconst{gset{\isacharunderscore}{\kern0pt}ops{\isachardot}{\kern0pt}gx{\isacharunderscore}{\kern0pt}tr}\ \isaconst{gzEq}\ \isaconst{gzMem}\ \isaconst{gzAll}\ \isavar{xops}\ \isavar{xar}\ \isavar{XA}\ \isabound{c{\isacharprime}{\kern0pt}}{\isacharparenright}{\kern0pt}{\isacharsemicolon}{\kern0pt}\ \isaconst{prf{\isacharunderscore}{\kern0pt}derives{\isachardot}{\kern0pt}valid}\ {\isacharparenleft}{\kern0pt}\isaconst{gx{\isacharunderscore}{\kern0pt}zder}\ {\isacharparenleft}{\kern0pt}{\isasymlambda}{\isacharunderscore}{\kern0pt}{\isachardot}{\kern0pt}\ \isaconst{True}{\isacharparenright}{\kern0pt}\ {\isacharparenleft}{\kern0pt}{\isasymlambda}\isabound{c}{\isachardot}{\kern0pt}\ \isaconst{zf{\isacharunderscore}{\kern0pt}syntax{\isachardot}{\kern0pt}zf{\isacharunderscore}{\kern0pt}axiom}\ {\isasymlbrace}\isaconst{roNot}{\isasymrbrace}\ {\isasymlbrace}\isaconst{roOr}{\isasymrbrace}\ {\isasymlbrace}\isaconst{roEq}{\isasymrbrace}\ {\isadigit{1}}{\isadigit{0}}\ {\isadigit{1}}{\isadigit{1}}\ \isavar{wac}\ \isabound{c}\ {\isasymor}\ \isavar{AxE}\ \isabound{c}{\isacharparenright}{\kern0pt}{\isacharparenright}{\kern0pt}\ \isavar{P}{\isacharsemicolon}{\kern0pt}\ \isaconst{zf{\isacharunderscore}{\kern0pt}syntax{\isachardot}{\kern0pt}zz{\isacharunderscore}{\kern0pt}xwf{\isacharunderscore}{\kern0pt}prf}\ {\isasymlbrace}\isaconst{roNot}{\isasymrbrace}\ {\isasymlbrace}\isaconst{roOr}{\isasymrbrace}\ {\isasymlbrace}\isaconst{roEq}{\isasymrbrace}\ {\isadigit{1}}{\isadigit{0}}\ {\isadigit{1}}{\isadigit{1}}\ \isavar{xops}\ \isavar{xar}\ \isavar{P}{\isacharsemicolon}{\kern0pt}\ \isavar{P}\ {\isasymC}{\isasymlbrakk}\isavar{{\isasymGamma}}\ {\isasymturnstile}\ \isavar{c}{\isasymrbrakk}{\isacharsemicolon}{\kern0pt}\ {\isasymAnd}\isabound{i}{\isachardot}{\kern0pt}\ \isaconst{free}\ \isabound{i}\ \isavar{{\isasymGamma}}\ {\isasymLongrightarrow}\ \isabound{i}\ {\isacharbar}{\kern0pt}{\isasymin}{\isacharbar}{\kern0pt}\ \isavar{X}{\isacharsemicolon}{\kern0pt}\ {\isasymAnd}\isabound{i}{\isachardot}{\kern0pt}\ \isaconst{free}\ \isabound{i}\ \isavar{c}\ {\isasymLongrightarrow}\ \isabound{i}\ {\isacharbar}{\kern0pt}{\isasymin}{\isacharbar}{\kern0pt}\ \isavar{X}{\isasymrbrakk}\ {\isasymLongrightarrow}\ \isaconst{gzf{\isacharunderscore}{\kern0pt}ent}\ \isavar{gp}\ {\isacharparenleft}{\kern0pt}\isaconst{gset{\isacharunderscore}{\kern0pt}sigW{\isachardot}{\kern0pt}gzTh}\ \isaconst{gzS}\ \isavar{X}\ {\isacharbar}{\kern0pt}{\isasymunion}{\isacharbar}{\kern0pt}\ \isaconst{gset{\isacharunderscore}{\kern0pt}ops{\isachardot}{\kern0pt}gx{\isacharunderscore}{\kern0pt}tr}\ \isaconst{gzEq}\ \isaconst{gzMem}\ \isaconst{gzAll}\ \isavar{xops}\ \isavar{xar}\ \isavar{XA}\ {\isacharbar}{\kern0pt}{\isacharbackquote}{\kern0pt}{\isacharbar}{\kern0pt}\ \isavar{{\isasymGamma}}{\isacharparenright}{\kern0pt}\ {\isacharparenleft}{\kern0pt}\isaconst{gset{\isacharunderscore}{\kern0pt}ops{\isachardot}{\kern0pt}gx{\isacharunderscore}{\kern0pt}tr}\ \isaconst{gzEq}\ \isaconst{gzMem}\ \isaconst{gzAll}\ \isavar{xops}\ \isavar{xar}\ \isavar{XA}\ \isavar{c}{\isacharparenright}{\kern0pt}}%
}%
\SNIP{Hybrids-Paper-Statements:thm:gzf-gzfW-0}{%
\isakeywordONE{thm}\isamarkupfalse%
\ gzf{\isacharunderscore}{\kern0pt}gzfW%
\isanewline%
}%
\SNIP{Hybrids-Paper-Statements:thm:gzf-gzfW-1}{%
\isa{{\isasymlbrakk}\isaconst{PSati}\ {\isasymin}\ \isavar{gp}{\isacharsemicolon}{\kern0pt}\ \isaconst{PInf}\ {\isasymin}\ \isavar{gp}{\isasymrbrakk}\ {\isasymLongrightarrow}\ \isaconst{gzfW}\ \isaconst{gzS}\ \isaconst{gzEq}\ \isaconst{gzMem}\ \isaconst{gzAll}\ {\isacharparenleft}{\kern0pt}\isaconst{wftx}\ \isaconst{gzE}{\isacharparenright}{\kern0pt}\ {\isacharparenleft}{\kern0pt}\isaconst{hstepx}\ \isaconst{gzE}{\isacharparenright}{\kern0pt}\ {\isacharparenleft}{\kern0pt}\isaconst{gzf{\isacharunderscore}{\kern0pt}ent}\ \isavar{gp}{\isacharparenright}{\kern0pt}\ \isaconst{gzEmp}\ \isaconst{gzPair}\ \isaconst{gzUni}\ \isaconst{gzPow}\ \isaconst{gzSep}\ \isaconst{gzRep}\ \isaconst{gzCh}\ \isaconst{gzOmg}}%
}%
\SNIP{Hybrids-Paper-Statements:thm:gzf-gzfW-fin-0}{%
\isakeywordONE{thm}\isamarkupfalse%
\ gzf{\isacharunderscore}{\kern0pt}gzfW{\isacharunderscore}{\kern0pt}fin%
\isanewline%
}%
\SNIP{Hybrids-Paper-Statements:thm:gzf-gzfW-fin-1}{%
\isa{\isaconst{PSati}\ {\isasymin}\ \isavar{gp}\ {\isasymLongrightarrow}\ \isaconst{gzfW{\isacharunderscore}{\kern0pt}fin}\ \isaconst{gzS}\ \isaconst{gzEq}\ \isaconst{gzMem}\ \isaconst{gzAll}\ {\isacharparenleft}{\kern0pt}\isaconst{wftx}\ \isaconst{gzE}{\isacharparenright}{\kern0pt}\ {\isacharparenleft}{\kern0pt}\isaconst{hstepx}\ \isaconst{gzE}{\isacharparenright}{\kern0pt}\ {\isacharparenleft}{\kern0pt}\isaconst{gzf{\isacharunderscore}{\kern0pt}ent}\ \isavar{gp}{\isacharparenright}{\kern0pt}\ \isaconst{gzEmp}\ \isaconst{gzPair}\ \isaconst{gzUni}\ \isaconst{gzPow}\ \isaconst{gzSep}\ \isaconst{gzRep}\ \isaconst{gzCh}}%
}%
\SNIP{Hybrids-Paper-Statements:thm:gzf-inf-0}{%
\isakeywordONE{thm}\isamarkupfalse%
\ gzf{\isacharunderscore}{\kern0pt}inf%
\isanewline%
}%
\SNIP{Hybrids-Paper-Statements:thm:gzf-inf-1}{%
\isa{\isaconst{PInf}\ {\isasymin}\ \isavar{gp}\ {\isasymLongrightarrow}\ \isaconst{gsetW{\isacharunderscore}{\kern0pt}inf}\ \isaconst{gzS}\ \isaconst{gzEq}\ \isaconst{gzMem}\ \isaconst{gzAll}\ {\isacharparenleft}{\kern0pt}\isaconst{wftx}\ \isaconst{gzE}{\isacharparenright}{\kern0pt}\ {\isacharparenleft}{\kern0pt}\isaconst{hstepx}\ \isaconst{gzE}{\isacharparenright}{\kern0pt}\ {\isacharparenleft}{\kern0pt}\isaconst{gzf{\isacharunderscore}{\kern0pt}ent}\ \isavar{gp}{\isacharparenright}{\kern0pt}\ \isaconst{gzEmp}\ \isaconst{gzPair}\ \isaconst{gzUni}\ \isaconst{gzOmg}}%
}%
\SNIP{Hybrids-Paper-Statements:thm:gzf-pair-0}{%
\isakeywordONE{thm}\isamarkupfalse%
\ gzf{\isacharunderscore}{\kern0pt}pair%
\isanewline%
}%
\SNIP{Hybrids-Paper-Statements:thm:gzf-pair-1}{%
\isa{\isaconst{gsetW{\isacharunderscore}{\kern0pt}pair}\ \isaconst{gzS}\ \isaconst{gzEq}\ \isaconst{gzMem}\ \isaconst{gzAll}\ {\isacharparenleft}{\kern0pt}\isaconst{wftx}\ \isaconst{gzE}{\isacharparenright}{\kern0pt}\ {\isacharparenleft}{\kern0pt}\isaconst{hstepx}\ \isaconst{gzE}{\isacharparenright}{\kern0pt}\ {\isacharparenleft}{\kern0pt}\isaconst{gzf{\isacharunderscore}{\kern0pt}ent}\ \isavar{gp}{\isacharparenright}{\kern0pt}\ \isaconst{gzPair}}%
}%
\SNIP{Hybrids-Paper-Statements:thm:gzf-pow-0}{%
\isakeywordONE{thm}\isamarkupfalse%
\ gzf{\isacharunderscore}{\kern0pt}pow%
\isanewline%
}%
\SNIP{Hybrids-Paper-Statements:thm:gzf-pow-1}{%
\isa{\isaconst{gsetW{\isacharunderscore}{\kern0pt}pow}\ \isaconst{gzS}\ \isaconst{gzEq}\ \isaconst{gzMem}\ \isaconst{gzAll}\ {\isacharparenleft}{\kern0pt}\isaconst{wftx}\ \isaconst{gzE}{\isacharparenright}{\kern0pt}\ {\isacharparenleft}{\kern0pt}\isaconst{hstepx}\ \isaconst{gzE}{\isacharparenright}{\kern0pt}\ {\isacharparenleft}{\kern0pt}\isaconst{gzf{\isacharunderscore}{\kern0pt}ent}\ \isavar{gp}{\isacharparenright}{\kern0pt}\ \isaconst{gzPow}}%
}%
\SNIP{Hybrids-Paper-Statements:thm:gzf-rep-0}{%
\isakeywordONE{thm}\isamarkupfalse%
\ gzf{\isacharunderscore}{\kern0pt}rep%
\isanewline%
}%
\SNIP{Hybrids-Paper-Statements:thm:gzf-rep-1}{%
\isa{\isaconst{gsetW{\isacharunderscore}{\kern0pt}rep}\ \isaconst{gzS}\ \isaconst{gzEq}\ \isaconst{gzMem}\ \isaconst{gzAll}\ {\isacharparenleft}{\kern0pt}\isaconst{wftx}\ \isaconst{gzE}{\isacharparenright}{\kern0pt}\ {\isacharparenleft}{\kern0pt}\isaconst{hstepx}\ \isaconst{gzE}{\isacharparenright}{\kern0pt}\ {\isacharparenleft}{\kern0pt}\isaconst{gzf{\isacharunderscore}{\kern0pt}ent}\ \isavar{gp}{\isacharparenright}{\kern0pt}\ \isaconst{gzRep}}%
}%
\SNIP{Hybrids-Paper-Statements:thm:gzf-rep-inst-0}{%
\isakeywordONE{thm}\isamarkupfalse%
\ gzf{\isacharunderscore}{\kern0pt}rep{\isacharunderscore}{\kern0pt}inst%
\isanewline%
}%
\SNIP{Hybrids-Paper-Statements:thm:gzf-rep-inst-1}{%
\isa{{\isasymlbrakk}\isaconst{PSati}\ {\isasymin}\ \isavar{gp}{\isacharsemicolon}{\kern0pt}\ \isaconst{wfcW}\ {\isacharparenleft}{\kern0pt}\isaconst{wftx}\ \isaconst{gzE}{\isacharparenright}{\kern0pt}\ \isavar{{\isasymGamma}}{\isacharsemicolon}{\kern0pt}\ \isaconst{gset{\isacharunderscore}{\kern0pt}ops{\isachardot}{\kern0pt}pure{\isacharunderscore}{\kern0pt}fm}\ \isaconst{gzEq}\ \isaconst{gzMem}\ \isaconst{gzAll}\ {\isacharparenleft}{\kern0pt}\isaconst{Suc}\ {\isacharparenleft}{\kern0pt}\isaconst{Suc}\ \isavar{k}{\isacharparenright}{\kern0pt}{\isacharparenright}{\kern0pt}\ \isavar{{\isasympsi}}{\isacharsemicolon}{\kern0pt}\ {\isasymAnd}\isabound{i}{\isachardot}{\kern0pt}\ \isabound{i}\ {\isacharless}{\kern0pt}\ \isavar{k}\ {\isasymLongrightarrow}\ \isaconst{gzS}\ {\isacharparenleft}{\kern0pt}\isaconst{trmVar}\ \isabound{i}{\isacharparenright}{\kern0pt}\ {\isacharbar}{\kern0pt}{\isasymin}{\isacharbar}{\kern0pt}\ \isavar{{\isasymGamma}}{\isasymrbrakk}\ {\isasymLongrightarrow}\ \isaconst{gzf{\isacharunderscore}{\kern0pt}ent}\ \isavar{gp}\ \isavar{{\isasymGamma}}\ {\isacharparenleft}{\kern0pt}\isaconst{gset{\isacharunderscore}{\kern0pt}ops{\isachardot}{\kern0pt}gz{\isacharunderscore}{\kern0pt}rep{\isacharunderscore}{\kern0pt}tau}\ \isaconst{gzEq}\ \isaconst{gzMem}\ \isaconst{gzAll}\ \isavar{{\isasympsi}}{\isacharparenright}{\kern0pt}}%
}%
\SNIP{Hybrids-Paper-Statements:thm:gzf-sep-0}{%
\isakeywordONE{thm}\isamarkupfalse%
\ gzf{\isacharunderscore}{\kern0pt}sep%
\isanewline%
}%
\SNIP{Hybrids-Paper-Statements:thm:gzf-sep-1}{%
\isa{\isaconst{gsetW{\isacharunderscore}{\kern0pt}sep}\ \isaconst{gzS}\ \isaconst{gzEq}\ \isaconst{gzMem}\ \isaconst{gzAll}\ {\isacharparenleft}{\kern0pt}\isaconst{wftx}\ \isaconst{gzE}{\isacharparenright}{\kern0pt}\ {\isacharparenleft}{\kern0pt}\isaconst{hstepx}\ \isaconst{gzE}{\isacharparenright}{\kern0pt}\ {\isacharparenleft}{\kern0pt}\isaconst{gzf{\isacharunderscore}{\kern0pt}ent}\ \isavar{gp}{\isacharparenright}{\kern0pt}\ \isaconst{gzSep}}%
}%
\SNIP{Hybrids-Paper-Statements:thm:gzf-union-0}{%
\isakeywordONE{thm}\isamarkupfalse%
\ gzf{\isacharunderscore}{\kern0pt}union%
\isanewline%
}%
\SNIP{Hybrids-Paper-Statements:thm:gzf-union-1}{%
\isa{\isaconst{gsetW{\isacharunderscore}{\kern0pt}union}\ \isaconst{gzS}\ \isaconst{gzEq}\ \isaconst{gzMem}\ \isaconst{gzAll}\ {\isacharparenleft}{\kern0pt}\isaconst{wftx}\ \isaconst{gzE}{\isacharparenright}{\kern0pt}\ {\isacharparenleft}{\kern0pt}\isaconst{hstepx}\ \isaconst{gzE}{\isacharparenright}{\kern0pt}\ {\isacharparenleft}{\kern0pt}\isaconst{gzf{\isacharunderscore}{\kern0pt}ent}\ \isavar{gp}{\isacharparenright}{\kern0pt}\ \isaconst{gzUni}}%
}%
\SNIP{Hybrids-Paper-Statements:thm:gzf-wff-0}{%
\isakeywordONE{thm}\isamarkupfalse%
\ gzf{\isacharunderscore}{\kern0pt}wff%
\isanewline%
}%
\SNIP{Hybrids-Paper-Statements:thm:gzf-wff-1}{%
\isa{\isaconst{gzf{\isacharunderscore}{\kern0pt}ent}\ \isavar{gp}\ \isavar{{\isasymGamma}}\ \isavar{c}\ {\isasymLongrightarrow}\ \isaconst{wftx}\ \isaconst{gzE}\ \isavar{c}}%
}%
\SNIP{Hybrids-Paper-Statements:thm:gzf-zf-embed-fin-0}{%
\isakeywordONE{thm}\isamarkupfalse%
\ gzf{\isacharunderscore}{\kern0pt}zf{\isacharunderscore}{\kern0pt}embed{\isacharunderscore}{\kern0pt}fin%
\isanewline%
}%
\SNIP{Hybrids-Paper-Statements:thm:gzf-zf-embed-fin-1}{%
\isa{{\isasymlbrakk}\isaconst{PSati}\ {\isasymin}\ \isavar{gp}{\isacharsemicolon}{\kern0pt}\ \isaconst{prf{\isacharunderscore}{\kern0pt}derives{\isachardot}{\kern0pt}valid}\ {\isacharparenleft}{\kern0pt}\isaconst{gz{\isacharunderscore}{\kern0pt}zder}\ {\isacharparenleft}{\kern0pt}{\isasymlambda}{\isacharunderscore}{\kern0pt}{\isachardot}{\kern0pt}\ \isaconst{True}{\isacharparenright}{\kern0pt}\ {\isacharparenleft}{\kern0pt}{\isasymlambda}\isabound{c}{\isachardot}{\kern0pt}\ \isabound{c}\ {\isasymnoteq}\ \isaconst{zf{\isacharunderscore}{\kern0pt}syntax{\isachardot}{\kern0pt}zf{\isacharunderscore}{\kern0pt}inf}\ {\isasymlbrace}\isaconst{roNot}{\isasymrbrace}\ {\isasymlbrace}\isaconst{roOr}{\isasymrbrace}\ {\isasymlbrace}\isaconst{roEq}{\isasymrbrace}\ {\isadigit{1}}{\isadigit{0}}\ {\isadigit{1}}{\isadigit{1}}{\isacharparenright}{\kern0pt}\ \isavar{wac}{\isacharparenright}{\kern0pt}\ \isavar{P}{\isacharsemicolon}{\kern0pt}\ \isaconst{zf{\isacharunderscore}{\kern0pt}syntax{\isachardot}{\kern0pt}zz{\isacharunderscore}{\kern0pt}zwf{\isacharunderscore}{\kern0pt}prf}\ {\isasymlbrace}\isaconst{roNot}{\isasymrbrace}\ {\isasymlbrace}\isaconst{roOr}{\isasymrbrace}\ {\isasymlbrace}\isaconst{roEq}{\isasymrbrace}\ {\isadigit{1}}{\isadigit{0}}\ {\isadigit{1}}{\isadigit{1}}\ \isavar{P}{\isacharsemicolon}{\kern0pt}\ \isavar{P}\ {\isasymC}{\isasymlbrakk}\isavar{{\isasymGamma}}\ {\isasymturnstile}\ \isavar{c}{\isasymrbrakk}{\isacharsemicolon}{\kern0pt}\ {\isasymAnd}\isabound{i}{\isachardot}{\kern0pt}\ \isaconst{free}\ \isabound{i}\ \isavar{{\isasymGamma}}\ {\isasymLongrightarrow}\ \isabound{i}\ {\isacharbar}{\kern0pt}{\isasymin}{\isacharbar}{\kern0pt}\ \isavar{X}{\isacharsemicolon}{\kern0pt}\ {\isasymAnd}\isabound{i}{\isachardot}{\kern0pt}\ \isaconst{free}\ \isabound{i}\ \isavar{c}\ {\isasymLongrightarrow}\ \isabound{i}\ {\isacharbar}{\kern0pt}{\isasymin}{\isacharbar}{\kern0pt}\ \isavar{X}{\isasymrbrakk}\ {\isasymLongrightarrow}\ \isaconst{gzf{\isacharunderscore}{\kern0pt}ent}\ \isavar{gp}\ {\isacharparenleft}{\kern0pt}\isaconst{gset{\isacharunderscore}{\kern0pt}sigW{\isachardot}{\kern0pt}gzTh}\ \isaconst{gzS}\ \isavar{X}\ {\isacharbar}{\kern0pt}{\isasymunion}{\isacharbar}{\kern0pt}\ \isaconst{gset{\isacharunderscore}{\kern0pt}ops{\isachardot}{\kern0pt}gz{\isacharunderscore}{\kern0pt}tr}\ \isaconst{gzEq}\ \isaconst{gzMem}\ \isaconst{gzAll}\ {\isacharbar}{\kern0pt}{\isacharbackquote}{\kern0pt}{\isacharbar}{\kern0pt}\ \isavar{{\isasymGamma}}{\isacharparenright}{\kern0pt}\ {\isacharparenleft}{\kern0pt}\isaconst{gset{\isacharunderscore}{\kern0pt}ops{\isachardot}{\kern0pt}gz{\isacharunderscore}{\kern0pt}tr}\ \isaconst{gzEq}\ \isaconst{gzMem}\ \isaconst{gzAll}\ \isavar{c}{\isacharparenright}{\kern0pt}}%
}%
\SNIP{Hybrids-Paper-Statements:thm:gzms-bsub-0}{%
\isakeywordONE{thm}\isamarkupfalse%
\ gzms{\isacharunderscore}{\kern0pt}bsub%
\isanewline%
}%
\SNIP{Hybrids-Paper-Statements:thm:gzms-bsub-1}{%
\isa{\isaconst{bsub}\ \isavar{x}\ {\isacharparenleft}{\kern0pt}\isaconst{subf{\isacharunderscore}{\kern0pt}lift}\ {\isadigit{0}}\ {\isadigit{1}}\ {\isacharparenleft}{\kern0pt}\isaconst{gzms}\ \isavar{ts}{\isacharparenright}{\kern0pt}\ {\isasymdownharpoonleft}\ \isavar{b}{\isacharparenright}{\kern0pt}\ {\isacharequal}{\kern0pt}\ \isaconst{gzms}\ {\isacharparenleft}{\kern0pt}\isavar{x}\ {\isacharhash}{\kern0pt}\ \isavar{ts}{\isacharparenright}{\kern0pt}\ {\isasymdownharpoonleft}\ \isavar{b}}%
}%
\SNIP{Hybrids-Paper-Statements:thm:gzthm-em-0}{%
\isakeywordONE{thm}\isamarkupfalse%
\ gzthm{\isacharunderscore}{\kern0pt}em%
\isanewline%
}%
\SNIP{Hybrids-Paper-Statements:thm:gzthm-em-1}{%
\isa{{\isasymlbrakk}\isaconst{gzwfC}\ \isavar{{\isasymGamma}}{\isacharsemicolon}{\kern0pt}\ \isaconst{zf{\isacharunderscore}{\kern0pt}syntax{\isachardot}{\kern0pt}zz{\isacharunderscore}{\kern0pt}zwf}\ {\isasymlbrace}\isaconst{roNot}{\isasymrbrace}\ {\isasymlbrace}\isaconst{roOr}{\isasymrbrace}\ {\isasymlbrace}\isaconst{roEq}{\isasymrbrace}\ {\isadigit{1}}{\isadigit{0}}\ {\isadigit{1}}{\isadigit{1}}\ \isavar{{\isasymphi}}{\isasymrbrakk}\ {\isasymLongrightarrow}\ \isaconst{gzthm}\ \isavar{wac}\ \isavar{{\isasymGamma}}\ {\isacharparenleft}{\kern0pt}\isavar{{\isasymphi}}\ \isactrlbold {\isasymor}\ \isactrlbold {\isasymnot}\isavar{{\isasymphi}}{\isacharparenright}{\kern0pt}}%
}%
\SNIP{Hybrids-Paper-Statements:thm:gzthm-ren-0}{%
\isakeywordONE{thm}\isamarkupfalse%
\ gzthm{\isacharunderscore}{\kern0pt}ren%
\isanewline%
}%
\SNIP{Hybrids-Paper-Statements:thm:gzthm-ren-1}{%
\isa{\isaconst{gzthm}\ \isavar{wac}\ \isavar{{\isasymGamma}}\ \isavar{c}\ {\isasymLongrightarrow}\ \isaconst{gzthm}\ \isavar{wac}\ {\isacharparenleft}{\kern0pt}\isaconst{zri{\isacharunderscore}{\kern0pt}sgT}\ \isavar{p}\ \isavar{k}\ \isavar{q}\ \isavar{d}\ {\isasymdownharpoonleft}\ \isavar{{\isasymGamma}}{\isacharparenright}{\kern0pt}\ {\isacharparenleft}{\kern0pt}\isaconst{zri{\isacharunderscore}{\kern0pt}sgT}\ \isavar{p}\ \isavar{k}\ \isavar{q}\ \isavar{d}\ {\isasymdownharpoonleft}\ \isavar{c}{\isacharparenright}{\kern0pt}}%
}%
\SNIP{Hybrids-Paper-Statements:thm:gzthm-wk-0}{%
\isakeywordONE{thm}\isamarkupfalse%
\ gzthm{\isacharunderscore}{\kern0pt}wk%
\isanewline%
}%
\SNIP{Hybrids-Paper-Statements:thm:gzthm-wk-1}{%
\isa{{\isasymlbrakk}\isaconst{gzthm}\ \isavar{wac}\ \isavar{{\isasymGamma}{\isadigit{1}}{\isachardot}{\kern0pt}{\isadigit{0}}}\ \isavar{c}{\isacharsemicolon}{\kern0pt}\ \isavar{{\isasymGamma}{\isadigit{1}}{\isachardot}{\kern0pt}{\isadigit{0}}}\ {\isacharbar}{\kern0pt}{\isasymsubseteq}{\isacharbar}{\kern0pt}\ \isavar{{\isasymGamma}}{\isacharsemicolon}{\kern0pt}\ \isaconst{gzwfC}\ \isavar{{\isasymGamma}}{\isasymrbrakk}\ {\isasymLongrightarrow}\ \isaconst{gzthm}\ \isavar{wac}\ \isavar{{\isasymGamma}}\ \isavar{c}}%
}%
\SNIP{Hybrids-Paper-Statements:thm:gzwf-induct-0}{%
\isakeywordONE{thm}\isamarkupfalse%
\ gzwf{\isacharunderscore}{\kern0pt}induct%
\isanewline%
}%
\SNIP{Hybrids-Paper-Statements:thm:gzwf-induct-1}{%
\isa{{\isasymlbrakk}\isaconst{zf{\isacharunderscore}{\kern0pt}syntax{\isachardot}{\kern0pt}zz{\isacharunderscore}{\kern0pt}zwf}\ {\isasymlbrace}\isaconst{roNot}{\isasymrbrace}\ {\isasymlbrace}\isaconst{roOr}{\isasymrbrace}\ {\isasymlbrace}\isaconst{roEq}{\isasymrbrace}\ {\isadigit{1}}{\isadigit{0}}\ {\isadigit{1}}{\isadigit{1}}\ \isavar{{\isasymphi}}{\isacharsemicolon}{\kern0pt}\ {\isasymAnd}\isabound{p}\ \isabound{q}{\isachardot}{\kern0pt}\ \isavar{P}\ {\isacharparenleft}{\kern0pt}\isaconst{trm{\isacharunderscore}{\kern0pt}rel{\isadigit{2}}{\isacharunderscore}{\kern0pt}prim{\isachardot}{\kern0pt}trmRel}\ {\isadigit{1}}{\isadigit{0}}\ {\isacharparenleft}{\kern0pt}\isaconst{trmVar}\ \isabound{p}{\isacharparenright}{\kern0pt}\ {\isacharparenleft}{\kern0pt}\isaconst{trmVar}\ \isabound{q}{\isacharparenright}{\kern0pt}{\isacharparenright}{\kern0pt}{\isacharsemicolon}{\kern0pt}\ {\isasymAnd}\isabound{p}\ \isabound{q}{\isachardot}{\kern0pt}\ \isavar{P}\ {\isacharparenleft}{\kern0pt}\isaconst{trmVar}\ \isabound{p}\ \isactrlbold {\isacharequal}{\kern0pt}\ \isaconst{trmVar}\ \isabound{q}{\isacharparenright}{\kern0pt}{\isacharsemicolon}{\kern0pt}\ {\isasymAnd}\isabound{a}{\isachardot}{\kern0pt}\ {\isasymlbrakk}\isaconst{zf{\isacharunderscore}{\kern0pt}syntax{\isachardot}{\kern0pt}zz{\isacharunderscore}{\kern0pt}zwf}\ {\isasymlbrace}\isaconst{roNot}{\isasymrbrace}\ {\isasymlbrace}\isaconst{roOr}{\isasymrbrace}\ {\isasymlbrace}\isaconst{roEq}{\isasymrbrace}\ {\isadigit{1}}{\isadigit{0}}\ {\isadigit{1}}{\isadigit{1}}\ \isabound{a}{\isacharsemicolon}{\kern0pt}\ \isavar{P}\ \isabound{a}{\isasymrbrakk}\ {\isasymLongrightarrow}\ \isavar{P}\ {\isacharparenleft}{\kern0pt}\isactrlbold {\isasymnot}\isabound{a}{\isacharparenright}{\kern0pt}{\isacharsemicolon}{\kern0pt}\ {\isasymAnd}\isabound{a}\ \isabound{b}{\isachardot}{\kern0pt}\ {\isasymlbrakk}\isaconst{zf{\isacharunderscore}{\kern0pt}syntax{\isachardot}{\kern0pt}zz{\isacharunderscore}{\kern0pt}zwf}\ {\isasymlbrace}\isaconst{roNot}{\isasymrbrace}\ {\isasymlbrace}\isaconst{roOr}{\isasymrbrace}\ {\isasymlbrace}\isaconst{roEq}{\isasymrbrace}\ {\isadigit{1}}{\isadigit{0}}\ {\isadigit{1}}{\isadigit{1}}\ \isabound{a}{\isacharsemicolon}{\kern0pt}\ \isaconst{zf{\isacharunderscore}{\kern0pt}syntax{\isachardot}{\kern0pt}zz{\isacharunderscore}{\kern0pt}zwf}\ {\isasymlbrace}\isaconst{roNot}{\isasymrbrace}\ {\isasymlbrace}\isaconst{roOr}{\isasymrbrace}\ {\isasymlbrace}\isaconst{roEq}{\isasymrbrace}\ {\isadigit{1}}{\isadigit{0}}\ {\isadigit{1}}{\isadigit{1}}\ \isabound{b}{\isacharsemicolon}{\kern0pt}\ \isavar{P}\ \isabound{a}{\isacharsemicolon}{\kern0pt}\ \isavar{P}\ \isabound{b}{\isasymrbrakk}\ {\isasymLongrightarrow}\ \isavar{P}\ {\isacharparenleft}{\kern0pt}\isabound{a}\ \isactrlbold {\isasymor}\ \isabound{b}{\isacharparenright}{\kern0pt}{\isacharsemicolon}{\kern0pt}\ {\isasymAnd}\isabound{b}{\isachardot}{\kern0pt}\ {\isasymlbrakk}\isaconst{zf{\isacharunderscore}{\kern0pt}syntax{\isachardot}{\kern0pt}zz{\isacharunderscore}{\kern0pt}zwf}\ {\isasymlbrace}\isaconst{roNot}{\isasymrbrace}\ {\isasymlbrace}\isaconst{roOr}{\isasymrbrace}\ {\isasymlbrace}\isaconst{roEq}{\isasymrbrace}\ {\isadigit{1}}{\isadigit{0}}\ {\isadigit{1}}{\isadigit{1}}\ \isabound{b}{\isacharsemicolon}{\kern0pt}\ \isavar{P}\ \isabound{b}{\isasymrbrakk}\ {\isasymLongrightarrow}\ \isavar{P}\ {\isacharparenleft}{\kern0pt}\isaconst{trm{\isacharunderscore}{\kern0pt}all{\isacharunderscore}{\kern0pt}prim{\isachardot}{\kern0pt}trmAll}\ {\isadigit{1}}{\isadigit{1}}\ \isabound{b}{\isacharparenright}{\kern0pt}{\isasymrbrakk}\ {\isasymLongrightarrow}\ \isavar{P}\ \isavar{{\isasymphi}}}%
}%
\SNIP{Hybrids-Paper-Statements:thm:hs-beta-0}{%
\isakeywordONE{thm}\isamarkupfalse%
\ hs{\isacharunderscore}{\kern0pt}beta%
\isanewline%
}%
\SNIP{Hybrids-Paper-Statements:thm:hs-beta-1}{%
\isa{\isaconst{wft}\ \isavar{t}\ {\isasymLongrightarrow}\ \isaconst{hstep}\ {\isacharparenleft}{\kern0pt}{\isacharparenleft}{\kern0pt}\isactrlbold {\isasymlambda}\isavar{b}{\isacharparenright}{\kern0pt}\ \isactrlbold {\isasymcdot}\ \isavar{t}{\isacharparenright}{\kern0pt}\ {\isacharparenleft}{\kern0pt}\isaconst{bsub}\ \isavar{t}\ \isavar{b}{\isacharparenright}{\kern0pt}}%
}%
\SNIP{Hybrids-Paper-Statements:thm:hstep-hstepx-0}{%
\isakeywordONE{thm}\isamarkupfalse%
\ hstep{\isacharunderscore}{\kern0pt}hstepx%
\isanewline%
}%
\SNIP{Hybrids-Paper-Statements:thm:hstep-hstepx-1}{%
\isa{\isaconst{hstep}\ \isavar{c}\ \isavar{c{\isacharprime}{\kern0pt}}\ {\isasymLongrightarrow}\ \isaconst{hstepx}\ \isavar{E}\ \isavar{c}\ \isavar{c{\isacharprime}{\kern0pt}}}%
}%
\SNIP{Hybrids-Paper-Statements:thm:rim-decode-0}{%
\isakeywordONE{thm}\isamarkupfalse%
\ rim{\isacharunderscore}{\kern0pt}decode%
\isanewline%
}%
\SNIP{Hybrids-Paper-Statements:thm:rim-decode-1}{%
\isa{\isaconst{rim{\isacharunderscore}{\kern0pt}hyp}\ \isavar{imp}\ {\isacharparenleft}{\kern0pt}\isaconst{rim{\isacharunderscore}{\kern0pt}Dc}\ {\isacharparenleft}{\kern0pt}\isaconst{gms{\isacharunderscore}{\kern0pt}subT}\ \isavar{{\isasymtau}}\ \isavar{A}{\isacharparenright}{\kern0pt}{\isacharparenright}{\kern0pt}\ \isaconst{gmsV}\ {\isacharparenleft}{\kern0pt}\isaconst{map}\ {\isacharparenleft}{\kern0pt}\isaconst{rga{\isachardot}{\kern0pt}cmLk}\ \isavar{{\isasymrho}}{\isacharparenright}{\kern0pt}\ {\isacharparenleft}{\kern0pt}\isaconst{rim{\isacharunderscore}{\kern0pt}U}\ {\isacharparenleft}{\kern0pt}\isaconst{gms{\isacharunderscore}{\kern0pt}subT}\ \isavar{{\isasymtau}}\ \isavar{A}{\isacharparenright}{\kern0pt}{\isacharparenright}{\kern0pt}{\isacharparenright}{\kern0pt}\ \isavar{x}\ \isavar{x{\isacharprime}{\kern0pt}}\ \isavar{w}\ {\isacharequal}{\kern0pt}\ \isaconst{rim{\isacharunderscore}{\kern0pt}hyp}\ \isavar{imp}\ \isavar{A}\ \isavar{{\isasymtau}}\ \isavar{{\isasymrho}}\ \isavar{x}\ \isavar{x{\isacharprime}{\kern0pt}}\ \isavar{w}}%
}%
\SNIP{Hybrids-Paper-Statements:thm:rim-hyp-agree-0}{%
\isakeywordONE{thm}\isamarkupfalse%
\ rim{\isacharunderscore}{\kern0pt}hyp{\isacharunderscore}{\kern0pt}agree%
\isanewline%
}%
\SNIP{Hybrids-Paper-Statements:thm:rim-hyp-agree-1}{%
\isa{{\isasymforall}\isabound{j}{\isasymin}\isaconst{rim{\isacharunderscore}{\kern0pt}fvT}\ \isavar{X}{\isachardot}{\kern0pt}\ \isavar{{\isasymtau}}\ \isabound{j}\ {\isacharequal}{\kern0pt}\ \isavar{{\isasymtau}{\isacharprime}{\kern0pt}}\ \isabound{j}\ {\isasymLongrightarrow}\ \isaconst{rim{\isacharunderscore}{\kern0pt}hyp}\ \isavar{imp}\ \isavar{X}\ \isavar{{\isasymtau}}\ \isavar{{\isasymrho}}\ \isavar{x}\ \isavar{x{\isacharprime}{\kern0pt}}\ \isavar{w}\ {\isacharequal}{\kern0pt}\ \isaconst{rim{\isacharunderscore}{\kern0pt}hyp}\ \isavar{imp}\ \isavar{X}\ \isavar{{\isasymtau}{\isacharprime}{\kern0pt}}\ \isavar{{\isasymrho}}\ \isavar{x}\ \isavar{x{\isacharprime}{\kern0pt}}\ \isavar{w}}%
}%
\SNIP{Hybrids-Paper-Statements:thm:rim-hyp-ren-0}{%
\isakeywordONE{thm}\isamarkupfalse%
\ rim{\isacharunderscore}{\kern0pt}hyp{\isacharunderscore}{\kern0pt}ren%
\isanewline%
}%
\SNIP{Hybrids-Paper-Statements:thm:rim-hyp-ren-1}{%
\isa{{\isasymlbrakk}\isaconst{strict{\isacharunderscore}{\kern0pt}mono{\isacharunderscore}{\kern0pt}on}\ \isactrlbold {\isasymnat}\ \isavar{s}{\isacharsemicolon}{\kern0pt}\ {\isasymAnd}\isabound{i}{\isachardot}{\kern0pt}\ \isaconst{rga{\isachardot}{\kern0pt}cmLk}\ \isavar{{\isasymrho}{\isacharprime}{\kern0pt}}\ {\isacharparenleft}{\kern0pt}\isavar{s}\ \isabound{i}{\isacharparenright}{\kern0pt}\ {\isacharequal}{\kern0pt}\ \isaconst{rga{\isachardot}{\kern0pt}cmLk}\ \isavar{{\isasymrho}}\ \isabound{i}{\isasymrbrakk}\ {\isasymLongrightarrow}\ \isaconst{rim{\isacharunderscore}{\kern0pt}hyp}\ \isavar{imp}\ \isavar{X}\ {\isacharparenleft}{\kern0pt}{\isasymlambda}\isabound{j}{\isachardot}{\kern0pt}\ \isaconst{gms{\isacharunderscore}{\kern0pt}renO}\ \isavar{s}\ {\isacharparenleft}{\kern0pt}\isavar{{\isasymtau}}\ \isabound{j}{\isacharparenright}{\kern0pt}{\isacharparenright}{\kern0pt}\ \isavar{{\isasymrho}{\isacharprime}{\kern0pt}}\ \isavar{x}\ \isavar{x{\isacharprime}{\kern0pt}}\ \isavar{w}\ {\isacharequal}{\kern0pt}\ \isaconst{rim{\isacharunderscore}{\kern0pt}hyp}\ \isavar{imp}\ \isavar{X}\ \isavar{{\isasymtau}}\ \isavar{{\isasymrho}}\ \isavar{x}\ \isavar{x{\isacharprime}{\kern0pt}}\ \isavar{w}}%
}%
\SNIP{Hybrids-Paper-Statements:thm:rim-hyp-sub-0}{%
\isakeywordONE{thm}\isamarkupfalse%
\ rim{\isacharunderscore}{\kern0pt}hyp{\isacharunderscore}{\kern0pt}sub%
\isanewline%
}%
\SNIP{Hybrids-Paper-Statements:thm:rim-hyp-sub-1}{%
\isa{\isaconst{rim{\isacharunderscore}{\kern0pt}hyp}\ \isavar{imp}\ {\isacharparenleft}{\kern0pt}\isaconst{gms{\isacharunderscore}{\kern0pt}subT}\ \isavar{{\isasymsigma}}\ \isavar{A}{\isacharparenright}{\kern0pt}\ \isavar{{\isasymtau}}\ \isavar{{\isasymrho}}\ \isavar{x}\ \isavar{x{\isacharprime}{\kern0pt}}\ \isavar{w}\ {\isacharequal}{\kern0pt}\ \isaconst{rim{\isacharunderscore}{\kern0pt}hyp}\ \isavar{imp}\ \isavar{A}\ {\isacharparenleft}{\kern0pt}\isaconst{gtm{\isacharunderscore}{\kern0pt}cmp}\ \isavar{{\isasymtau}}\ \isavar{{\isasymsigma}}{\isacharparenright}{\kern0pt}\ \isavar{{\isasymrho}}\ \isavar{x}\ \isavar{x{\isacharprime}{\kern0pt}}\ \isavar{w}}%
}%
\SNIP{Hybrids-Paper-Statements:thm:rim-per-R-0}{%
\isakeywordONE{thm}\isamarkupfalse%
\ rim{\isacharunderscore}{\kern0pt}per{\isacharunderscore}{\kern0pt}R%
\isanewline%
}%
\SNIP{Hybrids-Paper-Statements:thm:rim-per-R-1}{%
\isa{\isaconst{rim{\isacharunderscore}{\kern0pt}per}\ \isaconst{rim{\isacharunderscore}{\kern0pt}impR}\ \isavar{X}\ \isavar{{\isasymtau}}\ \isavar{{\isasymrho}}\ \isavar{z}\ \isavar{z{\isacharprime}{\kern0pt}}\ {\isacharequal}{\kern0pt}\ \isaconst{gmk{\isacharunderscore}{\kern0pt}per}\ \isavar{X}\ \isavar{{\isasymtau}}\ \isavar{{\isasymrho}}\ \isavar{z}\ \isavar{z{\isacharprime}{\kern0pt}}}%
}%
\SNIP{Hybrids-Paper-Statements:thm:rim-per-agree-0}{%
\isakeywordONE{thm}\isamarkupfalse%
\ rim{\isacharunderscore}{\kern0pt}per{\isacharunderscore}{\kern0pt}agree%
\isanewline%
}%
\SNIP{Hybrids-Paper-Statements:thm:rim-per-agree-1}{%
\isa{{\isasymforall}\isabound{j}{\isasymin}\isaconst{rim{\isacharunderscore}{\kern0pt}fvT}\ \isavar{X}{\isachardot}{\kern0pt}\ \isavar{{\isasymtau}}\ \isabound{j}\ {\isacharequal}{\kern0pt}\ \isavar{{\isasymtau}{\isacharprime}{\kern0pt}}\ \isabound{j}\ {\isasymLongrightarrow}\ \isaconst{rim{\isacharunderscore}{\kern0pt}per}\ \isavar{imp}\ \isavar{X}\ \isavar{{\isasymtau}}\ \isavar{{\isasymrho}}\ \isavar{z}\ \isavar{z{\isacharprime}{\kern0pt}}\ {\isacharequal}{\kern0pt}\ \isaconst{rim{\isacharunderscore}{\kern0pt}per}\ \isavar{imp}\ \isavar{X}\ \isavar{{\isasymtau}{\isacharprime}{\kern0pt}}\ \isavar{{\isasymrho}}\ \isavar{z}\ \isavar{z{\isacharprime}{\kern0pt}}}%
}%
\SNIP{Hybrids-Paper-Statements:thm:rim-per-bsub-0}{%
\isakeywordONE{thm}\isamarkupfalse%
\ rim{\isacharunderscore}{\kern0pt}per{\isacharunderscore}{\kern0pt}bsub%
\isanewline%
}%
\SNIP{Hybrids-Paper-Statements:thm:rim-per-bsub-1}{%
\isa{\isaconst{rim{\isacharunderscore}{\kern0pt}impS}\ \isavar{imp}\ {\isasymLongrightarrow}\ \isaconst{bsub}\ \isavar{a}\ {\isacharparenleft}{\kern0pt}\isaconst{rim{\isacharunderscore}{\kern0pt}per}\ \isavar{imp}\ \isavar{X}\ \isavar{{\isasymtau}}\ \isavar{{\isasymrho}}\ \isavar{z}\ \isavar{z{\isacharprime}{\kern0pt}}{\isacharparenright}{\kern0pt}\ {\isacharequal}{\kern0pt}\ \isaconst{rim{\isacharunderscore}{\kern0pt}per}\ \isavar{imp}\ \isavar{X}\ \isavar{{\isasymtau}}\ {\isacharparenleft}{\kern0pt}\isaconst{map}\ {\isacharparenleft}{\kern0pt}\isaconst{bsub}\ \isavar{a}{\isacharparenright}{\kern0pt}\ \isavar{{\isasymrho}}{\isacharparenright}{\kern0pt}\ {\isacharparenleft}{\kern0pt}\isaconst{bsub}\ \isavar{a}\ \isavar{z}{\isacharparenright}{\kern0pt}\ {\isacharparenleft}{\kern0pt}\isaconst{bsub}\ \isavar{a}\ \isavar{z{\isacharprime}{\kern0pt}}{\isacharparenright}{\kern0pt}}%
}%
\SNIP{Hybrids-Paper-Statements:thm:rim-per-lift-0}{%
\isakeywordONE{thm}\isamarkupfalse%
\ rim{\isacharunderscore}{\kern0pt}per{\isacharunderscore}{\kern0pt}lift%
\isanewline%
}%
\SNIP{Hybrids-Paper-Statements:thm:rim-per-lift-1}{%
\isa{\isaconst{rim{\isacharunderscore}{\kern0pt}impS}\ \isavar{imp}\ {\isasymLongrightarrow}\ \isaconst{lift}\ \isavar{k}\ \isavar{n}\ {\isacharparenleft}{\kern0pt}\isaconst{rim{\isacharunderscore}{\kern0pt}per}\ \isavar{imp}\ \isavar{X}\ \isavar{{\isasymtau}}\ \isavar{{\isasymrho}}\ \isavar{z}\ \isavar{z{\isacharprime}{\kern0pt}}{\isacharparenright}{\kern0pt}\ {\isacharequal}{\kern0pt}\ \isaconst{rim{\isacharunderscore}{\kern0pt}per}\ \isavar{imp}\ \isavar{X}\ \isavar{{\isasymtau}}\ {\isacharparenleft}{\kern0pt}\isaconst{map}\ {\isacharparenleft}{\kern0pt}\isaconst{lift}\ \isavar{k}\ \isavar{n}{\isacharparenright}{\kern0pt}\ \isavar{{\isasymrho}}{\isacharparenright}{\kern0pt}\ {\isacharparenleft}{\kern0pt}\isaconst{lift}\ \isavar{k}\ \isavar{n}\ \isavar{z}{\isacharparenright}{\kern0pt}\ {\isacharparenleft}{\kern0pt}\isaconst{lift}\ \isavar{k}\ \isavar{n}\ \isavar{z{\isacharprime}{\kern0pt}}{\isacharparenright}{\kern0pt}}%
}%
\SNIP{Hybrids-Paper-Statements:thm:rim-per-ren-0}{%
\isakeywordONE{thm}\isamarkupfalse%
\ rim{\isacharunderscore}{\kern0pt}per{\isacharunderscore}{\kern0pt}ren%
\isanewline%
}%
\SNIP{Hybrids-Paper-Statements:thm:rim-per-ren-1}{%
\isa{{\isasymlbrakk}\isaconst{strict{\isacharunderscore}{\kern0pt}mono{\isacharunderscore}{\kern0pt}on}\ \isactrlbold {\isasymnat}\ \isavar{s}{\isacharsemicolon}{\kern0pt}\ {\isasymAnd}\isabound{i}{\isachardot}{\kern0pt}\ \isaconst{rga{\isachardot}{\kern0pt}cmLk}\ \isavar{{\isasymrho}{\isacharprime}{\kern0pt}}\ {\isacharparenleft}{\kern0pt}\isavar{s}\ \isabound{i}{\isacharparenright}{\kern0pt}\ {\isacharequal}{\kern0pt}\ \isaconst{rga{\isachardot}{\kern0pt}cmLk}\ \isavar{{\isasymrho}}\ \isabound{i}{\isasymrbrakk}\ {\isasymLongrightarrow}\ \isaconst{rim{\isacharunderscore}{\kern0pt}per}\ \isavar{imp}\ \isavar{X}\ {\isacharparenleft}{\kern0pt}{\isasymlambda}\isabound{j}{\isachardot}{\kern0pt}\ \isaconst{gms{\isacharunderscore}{\kern0pt}renO}\ \isavar{s}\ {\isacharparenleft}{\kern0pt}\isavar{{\isasymtau}}\ \isabound{j}{\isacharparenright}{\kern0pt}{\isacharparenright}{\kern0pt}\ \isavar{{\isasymrho}{\isacharprime}{\kern0pt}}\ \isavar{z}\ \isavar{z{\isacharprime}{\kern0pt}}\ {\isacharequal}{\kern0pt}\ \isaconst{rim{\isacharunderscore}{\kern0pt}per}\ \isavar{imp}\ \isavar{X}\ \isavar{{\isasymtau}}\ \isavar{{\isasymrho}}\ \isavar{z}\ \isavar{z{\isacharprime}{\kern0pt}}}%
}%
\SNIP{Hybrids-Paper-Statements:thm:rim-per-sub-0}{%
\isakeywordONE{thm}\isamarkupfalse%
\ rim{\isacharunderscore}{\kern0pt}per{\isacharunderscore}{\kern0pt}sub%
\isanewline%
}%
\SNIP{Hybrids-Paper-Statements:thm:rim-per-sub-1}{%
\isa{\isaconst{rim{\isacharunderscore}{\kern0pt}per}\ \isavar{imp}\ {\isacharparenleft}{\kern0pt}\isaconst{gms{\isacharunderscore}{\kern0pt}subT}\ \isavar{{\isasymsigma}}\ \isavar{A}{\isacharparenright}{\kern0pt}\ \isavar{{\isasymtau}}\ \isavar{{\isasymrho}}\ \isavar{z}\ \isavar{z{\isacharprime}{\kern0pt}}\ {\isacharequal}{\kern0pt}\ \isaconst{rim{\isacharunderscore}{\kern0pt}per}\ \isavar{imp}\ \isavar{A}\ {\isacharparenleft}{\kern0pt}\isaconst{gtm{\isacharunderscore}{\kern0pt}cmp}\ \isavar{{\isasymtau}}\ \isavar{{\isasymsigma}}{\isacharparenright}{\kern0pt}\ \isavar{{\isasymrho}}\ \isavar{z}\ \isavar{z{\isacharprime}{\kern0pt}}}%
}%
\SNIP{Hybrids-Paper-Statements:thm:rim-per-sub1-0}{%
\isakeywordONE{thm}\isamarkupfalse%
\ rim{\isacharunderscore}{\kern0pt}per{\isacharunderscore}{\kern0pt}sub{\isadigit{1}}%
\isanewline%
}%
\SNIP{Hybrids-Paper-Statements:thm:rim-per-sub1-1}{%
\isa{\isaconst{rim{\isacharunderscore}{\kern0pt}impS}\ \isavar{imp}\ {\isasymLongrightarrow}\ {\isacharbrackleft}{\kern0pt}\isavar{i}{\isasymZpinj}\isavar{s}{\isacharbrackright}{\kern0pt}\isaconst{rim{\isacharunderscore}{\kern0pt}per}\ \isavar{imp}\ \isavar{X}\ \isavar{{\isasymtau}}\ \isavar{{\isasymrho}}\ \isavar{z}\ \isavar{z{\isacharprime}{\kern0pt}}\ {\isacharequal}{\kern0pt}\ \isaconst{rim{\isacharunderscore}{\kern0pt}per}\ \isavar{imp}\ \isavar{X}\ \isavar{{\isasymtau}}\ {\isacharparenleft}{\kern0pt}\isaconst{map}\ {\isacharparenleft}{\kern0pt}\isaconst{sub{\isadigit{1}}}\ \isavar{i}\ \isavar{s}{\isacharparenright}{\kern0pt}\ \isavar{{\isasymrho}}{\isacharparenright}{\kern0pt}\ {\isacharparenleft}{\kern0pt}{\isacharbrackleft}{\kern0pt}\isavar{i}{\isasymZpinj}\isavar{s}{\isacharbrackright}{\kern0pt}\isavar{z}{\isacharparenright}{\kern0pt}\ {\isacharparenleft}{\kern0pt}{\isacharbrackleft}{\kern0pt}\isavar{i}{\isasymZpinj}\isavar{s}{\isacharbrackright}{\kern0pt}\isavar{z{\isacharprime}{\kern0pt}}{\isacharparenright}{\kern0pt}}%
}%
\SNIP{Hybrids-Paper-Statements:thm:rim-per-subf-0}{%
\isakeywordONE{thm}\isamarkupfalse%
\ rim{\isacharunderscore}{\kern0pt}per{\isacharunderscore}{\kern0pt}subf%
\isanewline%
}%
\SNIP{Hybrids-Paper-Statements:thm:rim-per-subf-1}{%
\isa{\isaconst{rim{\isacharunderscore}{\kern0pt}impS}\ \isavar{imp}\ {\isasymLongrightarrow}\ \isavar{g}\ {\isasymdownharpoonleft}\ \isaconst{rim{\isacharunderscore}{\kern0pt}per}\ \isavar{imp}\ \isavar{X}\ \isavar{{\isasymtau}}\ \isavar{{\isasymrho}}\ \isavar{z}\ \isavar{z{\isacharprime}{\kern0pt}}\ {\isacharequal}{\kern0pt}\ \isaconst{rim{\isacharunderscore}{\kern0pt}per}\ \isavar{imp}\ \isavar{X}\ \isavar{{\isasymtau}}\ {\isacharparenleft}{\kern0pt}\isaconst{map}\ {\isacharparenleft}{\kern0pt}{\isacharparenleft}{\kern0pt}{\isasymdownharpoonleft}{\isacharparenright}{\kern0pt}\ \isavar{g}{\isacharparenright}{\kern0pt}\ \isavar{{\isasymrho}}{\isacharparenright}{\kern0pt}\ {\isacharparenleft}{\kern0pt}\isavar{g}\ {\isasymdownharpoonleft}\ \isavar{z}{\isacharparenright}{\kern0pt}\ {\isacharparenleft}{\kern0pt}\isavar{g}\ {\isasymdownharpoonleft}\ \isavar{z{\isacharprime}{\kern0pt}}{\isacharparenright}{\kern0pt}}%
}%
\SNIP{Hybrids-Paper-Statements:thm:rim-pi-bsub1-0}{%
\isakeywordONE{thm}\isamarkupfalse%
\ rim{\isacharunderscore}{\kern0pt}pi{\isacharunderscore}{\kern0pt}bsub{\isadigit{1}}%
\isanewline%
}%
\SNIP{Hybrids-Paper-Statements:thm:rim-pi-bsub1-1}{%
\isa{\isaconst{rim{\isacharunderscore}{\kern0pt}impS}\ \isavar{imp}\ {\isasymLongrightarrow}\ \isaconst{bsub}\ \isavar{x}\ {\isacharparenleft}{\kern0pt}\isaconst{allq}\ {\isacharparenleft}{\kern0pt}\isaconst{allq}\ {\isacharparenleft}{\kern0pt}\isaconst{rim{\isacharunderscore}{\kern0pt}piB}\ \isavar{imp}\ \isavar{A}\ \isavar{B}\ \isavar{{\isasymtau}}\ {\isacharparenleft}{\kern0pt}\isaconst{map}\ {\isacharparenleft}{\kern0pt}\isaconst{lift}\ {\isadigit{0}}\ {\isadigit{3}}{\isacharparenright}{\kern0pt}\ \isavar{{\isasymrho}}{\isacharparenright}{\kern0pt}\ {\isacharparenleft}{\kern0pt}\isaconst{lift}\ {\isadigit{0}}\ {\isadigit{3}}\ \isavar{z}{\isacharparenright}{\kern0pt}\ {\isacharparenleft}{\kern0pt}\isaconst{lift}\ {\isadigit{0}}\ {\isadigit{3}}\ \isavar{z{\isacharprime}{\kern0pt}}{\isacharparenright}{\kern0pt}\ {\isacharparenleft}{\kern0pt}\isaconst{trmVar}\ {\isadigit{2}}{\isacharparenright}{\kern0pt}\ {\isacharparenleft}{\kern0pt}\isaconst{trmVar}\ {\isadigit{1}}{\isacharparenright}{\kern0pt}\ \isactrlbold v\isactrlsub {\isadigit{0}}{\isacharparenright}{\kern0pt}{\isacharparenright}{\kern0pt}{\isacharparenright}{\kern0pt}\ {\isacharequal}{\kern0pt}\ \isaconst{allq}\ {\isacharparenleft}{\kern0pt}\isaconst{allq}\ {\isacharparenleft}{\kern0pt}\isaconst{rim{\isacharunderscore}{\kern0pt}piB}\ \isavar{imp}\ \isavar{A}\ \isavar{B}\ \isavar{{\isasymtau}}\ {\isacharparenleft}{\kern0pt}\isaconst{map}\ {\isacharparenleft}{\kern0pt}\isaconst{lift}\ {\isadigit{0}}\ {\isadigit{2}}{\isacharparenright}{\kern0pt}\ \isavar{{\isasymrho}}{\isacharparenright}{\kern0pt}\ {\isacharparenleft}{\kern0pt}\isaconst{lift}\ {\isadigit{0}}\ {\isadigit{2}}\ \isavar{z}{\isacharparenright}{\kern0pt}\ {\isacharparenleft}{\kern0pt}\isaconst{lift}\ {\isadigit{0}}\ {\isadigit{2}}\ \isavar{z{\isacharprime}{\kern0pt}}{\isacharparenright}{\kern0pt}\ {\isacharparenleft}{\kern0pt}\isaconst{lift}\ {\isadigit{0}}\ {\isadigit{2}}\ \isavar{x}{\isacharparenright}{\kern0pt}\ {\isacharparenleft}{\kern0pt}\isaconst{trmVar}\ {\isadigit{1}}{\isacharparenright}{\kern0pt}\ \isactrlbold v\isactrlsub {\isadigit{0}}{\isacharparenright}{\kern0pt}{\isacharparenright}{\kern0pt}}%
}%
\SNIP{Hybrids-Paper-Statements:thm:rim-pi-bsub3-0}{%
\isakeywordONE{thm}\isamarkupfalse%
\ rim{\isacharunderscore}{\kern0pt}pi{\isacharunderscore}{\kern0pt}bsub{\isadigit{3}}%
\isanewline%
}%
\SNIP{Hybrids-Paper-Statements:thm:rim-pi-bsub3-1}{%
\isa{\isaconst{rim{\isacharunderscore}{\kern0pt}impS}\ \isavar{imp}\ {\isasymLongrightarrow}\ \isaconst{bsub}\ \isavar{w}\ {\isacharparenleft}{\kern0pt}\isaconst{rim{\isacharunderscore}{\kern0pt}piB}\ \isavar{imp}\ \isavar{A}\ \isavar{B}\ \isavar{{\isasymtau}}\ {\isacharparenleft}{\kern0pt}\isaconst{map}\ \isaconst{lift{\isacharunderscore}{\kern0pt}{\isadigit{0}}{\isacharunderscore}{\kern0pt}{\isadigit{1}}}\ \isavar{{\isasymrho}}{\isacharparenright}{\kern0pt}\ {\isacharparenleft}{\kern0pt}{\isasymupharpoonleft}\isavar{z}{\isacharparenright}{\kern0pt}\ {\isacharparenleft}{\kern0pt}{\isasymupharpoonleft}\isavar{z{\isacharprime}{\kern0pt}}{\isacharparenright}{\kern0pt}\ {\isacharparenleft}{\kern0pt}{\isasymupharpoonleft}\isavar{x}{\isacharparenright}{\kern0pt}\ {\isacharparenleft}{\kern0pt}{\isasymupharpoonleft}\isavar{x{\isacharprime}{\kern0pt}}{\isacharparenright}{\kern0pt}\ \isactrlbold v\isactrlsub {\isadigit{0}}{\isacharparenright}{\kern0pt}\ {\isacharequal}{\kern0pt}\ \isaconst{rim{\isacharunderscore}{\kern0pt}piB}\ \isavar{imp}\ \isavar{A}\ \isavar{B}\ \isavar{{\isasymtau}}\ \isavar{{\isasymrho}}\ \isavar{z}\ \isavar{z{\isacharprime}{\kern0pt}}\ \isavar{x}\ \isavar{x{\isacharprime}{\kern0pt}}\ \isavar{w}}%
}%
\SNIP{Hybrids-Paper-Statements:thm:sat-gzf-kur-fo-0}{%
\isakeywordONE{thm}\isamarkupfalse%
\ sat{\isacharunderscore}{\kern0pt}gzf{\isacharunderscore}{\kern0pt}kur{\isacharunderscore}{\kern0pt}fo%
\isanewline%
}%
\SNIP{Hybrids-Paper-Statements:thm:sat-gzf-kur-fo-1}{%
\isa{\isaconst{kur{\isacharunderscore}{\kern0pt}fo}\ \isaconst{gzS}\ \isaconst{gzEq}\ \isaconst{gzMem}\ \isaconst{gzAll}\ {\isacharparenleft}{\kern0pt}\isaconst{wftx}\ \isaconst{gzE}{\isacharparenright}{\kern0pt}\ {\isacharparenleft}{\kern0pt}\isaconst{hstepx}\ \isaconst{gzE}{\isacharparenright}{\kern0pt}\ {\isacharparenleft}{\kern0pt}\isaconst{gzf{\isacharunderscore}{\kern0pt}ent}\ \isavar{gp}{\isacharparenright}{\kern0pt}\ \isaconst{gzPair}\ \isaconst{gzUni}\ \isaconst{gzSep}\ \isaconst{gzEmp}\ \isaconst{gzRep}}%
}%
\SNIP{Hybrids-Paper-Statements:thm:sat-gzf-kur-fo-nind-0}{%
\isakeywordONE{thm}\isamarkupfalse%
\ sat{\isacharunderscore}{\kern0pt}gzf{\isacharunderscore}{\kern0pt}kur{\isacharunderscore}{\kern0pt}fo{\isacharunderscore}{\kern0pt}nind%
\isanewline%
}%
\SNIP{Hybrids-Paper-Statements:thm:sat-gzf-kur-fo-nind-1}{%
\isa{{\isasymlbrakk}\isaconst{PNind}\ {\isasymin}\ \isavar{gp}{\isacharsemicolon}{\kern0pt}\ \isaconst{PSati}\ {\isasymin}\ \isavar{gp}{\isasymrbrakk}\ {\isasymLongrightarrow}\ \isaconst{kur{\isacharunderscore}{\kern0pt}fo{\isacharunderscore}{\kern0pt}nind}\ \isaconst{gzS}\ \isaconst{gzEq}\ \isaconst{gzMem}\ \isaconst{gzAll}\ {\isacharparenleft}{\kern0pt}\isaconst{wftx}\ \isaconst{gzE}{\isacharparenright}{\kern0pt}\ {\isacharparenleft}{\kern0pt}\isaconst{hstepx}\ \isaconst{gzE}{\isacharparenright}{\kern0pt}\ {\isacharparenleft}{\kern0pt}\isaconst{gzf{\isacharunderscore}{\kern0pt}ent}\ \isavar{gp}{\isacharparenright}{\kern0pt}\ \isaconst{gzPair}\ \isaconst{gzUni}\ \isaconst{gzSep}\ \isaconst{gzEmp}\ \isaconst{gzRep}}%
}%
\SNIP{Hybrids-Paper-Statements:thm:tc-SC-embed-0}{%
\isakeywordONE{thm}\isamarkupfalse%
\ tc{\isacharunderscore}{\kern0pt}SC{\isacharunderscore}{\kern0pt}embed%
\isanewline%
}%
\SNIP{Hybrids-Paper-Statements:thm:tc-SC-embed-1}{%
\isa{{\isasymlbrakk}\isaconst{PSati}\ {\isasymin}\ \isavar{gp}{\isacharsemicolon}{\kern0pt}\ \isaconst{PInf}\ {\isasymin}\ \isavar{gp}{\isacharsemicolon}{\kern0pt}\ \isaconst{PFound}\ {\isasymin}\ \isavar{gp}{\isacharsemicolon}{\kern0pt}\ \isaconst{prf{\isacharunderscore}{\kern0pt}derives{\isachardot}{\kern0pt}valid}\ {\isacharparenleft}{\kern0pt}\isaconst{gx{\isacharunderscore}{\kern0pt}zder}\ {\isacharparenleft}{\kern0pt}{\isasymlambda}{\isacharunderscore}{\kern0pt}{\isachardot}{\kern0pt}\ \isaconst{True}{\isacharparenright}{\kern0pt}\ {\isacharparenleft}{\kern0pt}{\isasymlambda}\isabound{c}{\isachardot}{\kern0pt}\ \isaconst{zf{\isacharunderscore}{\kern0pt}syntax{\isachardot}{\kern0pt}zf{\isacharunderscore}{\kern0pt}axiom}\ {\isasymlbrace}\isaconst{roNot}{\isasymrbrace}\ {\isasymlbrace}\isaconst{roOr}{\isasymrbrace}\ {\isasymlbrace}\isaconst{roEq}{\isasymrbrace}\ {\isadigit{1}}{\isadigit{0}}\ {\isadigit{1}}{\isadigit{1}}\ \isavar{wac}\ \isabound{c}\ {\isasymor}\ \isaconst{tcAx}\ \isabound{c}{\isacharparenright}{\kern0pt}{\isacharparenright}{\kern0pt}\ \isavar{P}{\isacharsemicolon}{\kern0pt}\ \isaconst{zf{\isacharunderscore}{\kern0pt}syntax{\isachardot}{\kern0pt}zz{\isacharunderscore}{\kern0pt}xwf{\isacharunderscore}{\kern0pt}prf}\ {\isasymlbrace}\isaconst{roNot}{\isasymrbrace}\ {\isasymlbrace}\isaconst{roOr}{\isasymrbrace}\ {\isasymlbrace}\isaconst{roEq}{\isasymrbrace}\ {\isadigit{1}}{\isadigit{0}}\ {\isadigit{1}}{\isadigit{1}}\ {\isacharbraceleft}{\kern0pt}{\isadigit{2}}{\isadigit{4}}{\isacharbraceright}{\kern0pt}\ {\isacharparenleft}{\kern0pt}{\isasymlambda}{\isacharunderscore}{\kern0pt}{\isachardot}{\kern0pt}\ {\isadigit{2}}{\isacharparenright}{\kern0pt}\ \isavar{P}{\isacharsemicolon}{\kern0pt}\ \isavar{P}\ {\isasymC}{\isasymlbrakk}\isavar{{\isasymGamma}}\ {\isasymturnstile}\ \isavar{c}{\isasymrbrakk}{\isacharsemicolon}{\kern0pt}\ {\isasymAnd}\isabound{i}{\isachardot}{\kern0pt}\ \isaconst{free}\ \isabound{i}\ \isavar{{\isasymGamma}}\ {\isasymLongrightarrow}\ \isabound{i}\ {\isacharbar}{\kern0pt}{\isasymin}{\isacharbar}{\kern0pt}\ \isavar{X}{\isacharsemicolon}{\kern0pt}\ {\isasymAnd}\isabound{i}{\isachardot}{\kern0pt}\ \isaconst{free}\ \isabound{i}\ \isavar{c}\ {\isasymLongrightarrow}\ \isabound{i}\ {\isacharbar}{\kern0pt}{\isasymin}{\isacharbar}{\kern0pt}\ \isavar{X}{\isasymrbrakk}\ {\isasymLongrightarrow}\ \isaconst{gzf{\isacharunderscore}{\kern0pt}ent}\ \isavar{gp}\ {\isacharparenleft}{\kern0pt}\isaconst{gset{\isacharunderscore}{\kern0pt}sigW{\isachardot}{\kern0pt}gzTh}\ \isaconst{gzS}\ \isavar{X}\ {\isacharbar}{\kern0pt}{\isasymunion}{\isacharbar}{\kern0pt}\ \isaconst{gset{\isacharunderscore}{\kern0pt}ops{\isachardot}{\kern0pt}gx{\isacharunderscore}{\kern0pt}tr}\ \isaconst{gzEq}\ \isaconst{gzMem}\ \isaconst{gzAll}\ {\isacharbraceleft}{\kern0pt}{\isadigit{2}}{\isadigit{4}}{\isacharbraceright}{\kern0pt}\ {\isacharparenleft}{\kern0pt}{\isasymlambda}{\isacharunderscore}{\kern0pt}{\isachardot}{\kern0pt}\ {\isadigit{2}}{\isacharparenright}{\kern0pt}\ {\isacharparenleft}{\kern0pt}{\isasymlambda}\isabound{op}\ \isabound{ts}{\isachardot}{\kern0pt}\ \isaconst{tc{\isacharunderscore}{\kern0pt}base{\isachardot}{\kern0pt}tcSat}\ \isaconst{gzEq}\ \isaconst{gzMem}\ \isaconst{gzAll}\ \isaconst{gzPair}\ \isaconst{gzUni}\ \isaconst{gzSep}\ \isaconst{gzEmp}\ {\isacharparenleft}{\kern0pt}\isabound{ts}\ {\isacharbang}{\kern0pt}\ {\isadigit{0}}{\isacharparenright}{\kern0pt}\ {\isacharparenleft}{\kern0pt}\isabound{ts}\ {\isacharbang}{\kern0pt}\ {\isadigit{1}}{\isacharparenright}{\kern0pt}{\isacharparenright}{\kern0pt}\ {\isacharbar}{\kern0pt}{\isacharbackquote}{\kern0pt}{\isacharbar}{\kern0pt}\ \isavar{{\isasymGamma}}{\isacharparenright}{\kern0pt}\ {\isacharparenleft}{\kern0pt}\isaconst{gset{\isacharunderscore}{\kern0pt}ops{\isachardot}{\kern0pt}gx{\isacharunderscore}{\kern0pt}tr}\ \isaconst{gzEq}\ \isaconst{gzMem}\ \isaconst{gzAll}\ {\isacharbraceleft}{\kern0pt}{\isadigit{2}}{\isadigit{4}}{\isacharbraceright}{\kern0pt}\ {\isacharparenleft}{\kern0pt}{\isasymlambda}{\isacharunderscore}{\kern0pt}{\isachardot}{\kern0pt}\ {\isadigit{2}}{\isacharparenright}{\kern0pt}\ {\isacharparenleft}{\kern0pt}{\isasymlambda}\isabound{op}\ \isabound{ts}{\isachardot}{\kern0pt}\ \isaconst{tc{\isacharunderscore}{\kern0pt}base{\isachardot}{\kern0pt}tcSat}\ \isaconst{gzEq}\ \isaconst{gzMem}\ \isaconst{gzAll}\ \isaconst{gzPair}\ \isaconst{gzUni}\ \isaconst{gzSep}\ \isaconst{gzEmp}\ {\isacharparenleft}{\kern0pt}\isabound{ts}\ {\isacharbang}{\kern0pt}\ {\isadigit{0}}{\isacharparenright}{\kern0pt}\ {\isacharparenleft}{\kern0pt}\isabound{ts}\ {\isacharbang}{\kern0pt}\ {\isadigit{1}}{\isacharparenright}{\kern0pt}{\isacharparenright}{\kern0pt}\ \isavar{c}{\isacharparenright}{\kern0pt}}%
}%
\SNIP{Hybrids-Paper-Statements:thm:tu-truth-embed-0}{%
\isakeywordONE{thm}\isamarkupfalse%
\ tu{\isacharunderscore}{\kern0pt}truth{\isacharunderscore}{\kern0pt}embed%
\isanewline%
}%
\SNIP{Hybrids-Paper-Statements:thm:tu-truth-embed-1}{%
\isa{{\isasymlbrakk}\isaconst{PSati}\ {\isasymin}\ \isavar{gp}{\isacharsemicolon}{\kern0pt}\ \isaconst{PInf}\ {\isasymin}\ \isavar{gp}{\isacharsemicolon}{\kern0pt}\ \isaconst{PFound}\ {\isasymin}\ \isavar{gp}{\isacharsemicolon}{\kern0pt}\ \isaconst{prf{\isacharunderscore}{\kern0pt}derives{\isachardot}{\kern0pt}valid}\ {\isacharparenleft}{\kern0pt}\isaconst{gx{\isacharunderscore}{\kern0pt}zder}\ {\isacharparenleft}{\kern0pt}{\isasymlambda}{\isacharunderscore}{\kern0pt}{\isachardot}{\kern0pt}\ \isaconst{True}{\isacharparenright}{\kern0pt}\ {\isacharparenleft}{\kern0pt}{\isasymlambda}\isabound{c}{\isachardot}{\kern0pt}\ \isaconst{zf{\isacharunderscore}{\kern0pt}syntax{\isachardot}{\kern0pt}zf{\isacharunderscore}{\kern0pt}axiom}\ {\isasymlbrace}\isaconst{roNot}{\isasymrbrace}\ {\isasymlbrace}\isaconst{roOr}{\isasymrbrace}\ {\isasymlbrace}\isaconst{roEq}{\isasymrbrace}\ {\isadigit{1}}{\isadigit{0}}\ {\isadigit{1}}{\isadigit{1}}\ \isavar{wac}\ \isabound{c}\ {\isasymor}\ \isaconst{tuAx}\ \isabound{c}{\isacharparenright}{\kern0pt}{\isacharparenright}{\kern0pt}\ \isavar{P}{\isacharsemicolon}{\kern0pt}\ \isaconst{zf{\isacharunderscore}{\kern0pt}syntax{\isachardot}{\kern0pt}zz{\isacharunderscore}{\kern0pt}xwf{\isacharunderscore}{\kern0pt}prf}\ {\isasymlbrace}\isaconst{roNot}{\isasymrbrace}\ {\isasymlbrace}\isaconst{roOr}{\isasymrbrace}\ {\isasymlbrace}\isaconst{roEq}{\isasymrbrace}\ {\isadigit{1}}{\isadigit{0}}\ {\isadigit{1}}{\isadigit{1}}\ {\isacharbraceleft}{\kern0pt}{\isadigit{2}}{\isadigit{5}}{\isacharbraceright}{\kern0pt}\ {\isacharparenleft}{\kern0pt}{\isasymlambda}{\isacharunderscore}{\kern0pt}{\isachardot}{\kern0pt}\ {\isadigit{1}}{\isacharparenright}{\kern0pt}\ \isavar{P}{\isacharsemicolon}{\kern0pt}\ \isavar{P}\ {\isasymC}{\isasymlbrakk}\isavar{{\isasymGamma}}\ {\isasymturnstile}\ \isavar{c}{\isasymrbrakk}{\isacharsemicolon}{\kern0pt}\ {\isasymAnd}\isabound{i}{\isachardot}{\kern0pt}\ \isaconst{free}\ \isabound{i}\ \isavar{{\isasymGamma}}\ {\isasymLongrightarrow}\ \isabound{i}\ {\isacharbar}{\kern0pt}{\isasymin}{\isacharbar}{\kern0pt}\ \isavar{X}{\isacharsemicolon}{\kern0pt}\ {\isasymAnd}\isabound{i}{\isachardot}{\kern0pt}\ \isaconst{free}\ \isabound{i}\ \isavar{c}\ {\isasymLongrightarrow}\ \isabound{i}\ {\isacharbar}{\kern0pt}{\isasymin}{\isacharbar}{\kern0pt}\ \isavar{X}{\isasymrbrakk}\ {\isasymLongrightarrow}\ \isaconst{gzf{\isacharunderscore}{\kern0pt}ent}\ \isavar{gp}\ {\isacharparenleft}{\kern0pt}\isaconst{gset{\isacharunderscore}{\kern0pt}sigW{\isachardot}{\kern0pt}gzTh}\ \isaconst{gzS}\ \isavar{X}\ {\isacharbar}{\kern0pt}{\isasymunion}{\isacharbar}{\kern0pt}\ \isaconst{gset{\isacharunderscore}{\kern0pt}ops{\isachardot}{\kern0pt}gx{\isacharunderscore}{\kern0pt}tr}\ \isaconst{gzEq}\ \isaconst{gzMem}\ \isaconst{gzAll}\ {\isacharbraceleft}{\kern0pt}{\isadigit{2}}{\isadigit{5}}{\isacharbraceright}{\kern0pt}\ {\isacharparenleft}{\kern0pt}{\isasymlambda}{\isacharunderscore}{\kern0pt}{\isachardot}{\kern0pt}\ {\isadigit{1}}{\isacharparenright}{\kern0pt}\ {\isacharparenleft}{\kern0pt}{\isasymlambda}\isabound{op}\ \isabound{ts}{\isachardot}{\kern0pt}\ \isaconst{tc{\isacharunderscore}{\kern0pt}base{\isachardot}{\kern0pt}tu{\isacharunderscore}{\kern0pt}T}\ \isaconst{gzEq}\ \isaconst{gzMem}\ \isaconst{gzAll}\ \isaconst{gzPair}\ \isaconst{gzUni}\ \isaconst{gzSep}\ \isaconst{gzEmp}\ {\isacharparenleft}{\kern0pt}\isabound{ts}\ {\isacharbang}{\kern0pt}\ {\isadigit{0}}{\isacharparenright}{\kern0pt}{\isacharparenright}{\kern0pt}\ {\isacharbar}{\kern0pt}{\isacharbackquote}{\kern0pt}{\isacharbar}{\kern0pt}\ \isavar{{\isasymGamma}}{\isacharparenright}{\kern0pt}\ {\isacharparenleft}{\kern0pt}\isaconst{gset{\isacharunderscore}{\kern0pt}ops{\isachardot}{\kern0pt}gx{\isacharunderscore}{\kern0pt}tr}\ \isaconst{gzEq}\ \isaconst{gzMem}\ \isaconst{gzAll}\ {\isacharbraceleft}{\kern0pt}{\isadigit{2}}{\isadigit{5}}{\isacharbraceright}{\kern0pt}\ {\isacharparenleft}{\kern0pt}{\isasymlambda}{\isacharunderscore}{\kern0pt}{\isachardot}{\kern0pt}\ {\isadigit{1}}{\isacharparenright}{\kern0pt}\ {\isacharparenleft}{\kern0pt}{\isasymlambda}\isabound{op}\ \isabound{ts}{\isachardot}{\kern0pt}\ \isaconst{tc{\isacharunderscore}{\kern0pt}base{\isachardot}{\kern0pt}tu{\isacharunderscore}{\kern0pt}T}\ \isaconst{gzEq}\ \isaconst{gzMem}\ \isaconst{gzAll}\ \isaconst{gzPair}\ \isaconst{gzUni}\ \isaconst{gzSep}\ \isaconst{gzEmp}\ {\isacharparenleft}{\kern0pt}\isabound{ts}\ {\isacharbang}{\kern0pt}\ {\isadigit{0}}{\isacharparenright}{\kern0pt}{\isacharparenright}{\kern0pt}\ \isavar{c}{\isacharparenright}{\kern0pt}}%
}%
\SNIP{Hybrids-Paper-Statements:thm:zd-allE-0}{%
\isakeywordONE{thm}\isamarkupfalse%
\ zd{\isacharunderscore}{\kern0pt}allE%
\isanewline%
}%
\SNIP{Hybrids-Paper-Statements:thm:zd-allE-1}{%
\isa{\isavar{P}\ {\isasymC}{\isasymlbrakk}\isavar{{\isasymGamma}}\ {\isasymturnstile}\ \isaconst{trm{\isacharunderscore}{\kern0pt}all{\isacharunderscore}{\kern0pt}prim{\isachardot}{\kern0pt}trmAll}\ {\isadigit{1}}{\isadigit{1}}\ \isavar{b}{\isasymrbrakk}\ {\isasymLongrightarrow}\ \isaconst{gz{\isacharunderscore}{\kern0pt}zder}\ \isavar{Dn}\ \isavar{Ax}\ \isavar{wac}\ \isavar{P}\ \isavar{{\isasymGamma}}\ {\isacharparenleft}{\kern0pt}\isaconst{binst}\ \isavar{a}\ \isavar{b}{\isacharparenright}{\kern0pt}}%
}%
\SNIP{Hybrids-Paper-Statements:thm:zd-allI-0}{%
\isakeywordONE{thm}\isamarkupfalse%
\ zd{\isacharunderscore}{\kern0pt}allI%
\isanewline%
}%
\SNIP{Hybrids-Paper-Statements:thm:zd-allI-1}{%
\isa{\isavar{P}\ {\isasymC}{\isasymlbrakk}{\isasymupharpoonleft}\isavar{{\isasymGamma}}\ {\isasymturnstile}\ \isavar{b}{\isasymrbrakk}\ {\isasymLongrightarrow}\ \isaconst{gz{\isacharunderscore}{\kern0pt}zder}\ \isavar{Dn}\ \isavar{Ax}\ \isavar{wac}\ \isavar{P}\ \isavar{{\isasymGamma}}\ {\isacharparenleft}{\kern0pt}\isaconst{trm{\isacharunderscore}{\kern0pt}all{\isacharunderscore}{\kern0pt}prim{\isachardot}{\kern0pt}trmAll}\ {\isadigit{1}}{\isadigit{1}}\ \isavar{b}{\isacharparenright}{\kern0pt}}%
}%
\SNIP{Hybrids-Paper-Statements:thm:zd-ax-0}{%
\isakeywordONE{thm}\isamarkupfalse%
\ zd{\isacharunderscore}{\kern0pt}ax%
\isanewline%
}%
\SNIP{Hybrids-Paper-Statements:thm:zd-ax-1}{%
\isa{{\isasymlbrakk}\isaconst{zf{\isacharunderscore}{\kern0pt}syntax{\isachardot}{\kern0pt}zf{\isacharunderscore}{\kern0pt}axiom}\ {\isasymlbrace}\isaconst{roNot}{\isasymrbrace}\ {\isasymlbrace}\isaconst{roOr}{\isasymrbrace}\ {\isasymlbrace}\isaconst{roEq}{\isasymrbrace}\ {\isadigit{1}}{\isadigit{0}}\ {\isadigit{1}}{\isadigit{1}}\ \isavar{wac}\ \isavar{c}{\isacharsemicolon}{\kern0pt}\ \isavar{Ax}\ \isavar{c}{\isasymrbrakk}\ {\isasymLongrightarrow}\ \isaconst{gz{\isacharunderscore}{\kern0pt}zder}\ \isavar{Dn}\ \isavar{Ax}\ \isavar{wac}\ \isavar{P}\ \isavar{{\isasymGamma}}\ \isavar{c}}%
}%
\SNIP{Hybrids-Paper-Statements:thm:zd-disjE-0}{%
\isakeywordONE{thm}\isamarkupfalse%
\ zd{\isacharunderscore}{\kern0pt}disjE%
\isanewline%
}%
\SNIP{Hybrids-Paper-Statements:thm:zd-disjE-1}{%
\isa{{\isasymlbrakk}\isavar{P}\ {\isasymC}{\isasymlbrakk}\isavar{{\isasymGamma}}\ {\isasymturnstile}\ \isavar{a}\ \isactrlbold {\isasymor}\ \isavar{b}{\isasymrbrakk}{\isacharsemicolon}{\kern0pt}\ \isavar{P}\ {\isasymC}{\isasymlbrakk}\isavar{a}\ {\isasymtriangleright}\ \isavar{{\isasymGamma}}\ {\isasymturnstile}\ \isavar{c}{\isasymrbrakk}{\isacharsemicolon}{\kern0pt}\ \isavar{P}\ {\isasymC}{\isasymlbrakk}\isavar{b}\ {\isasymtriangleright}\ \isavar{{\isasymGamma}}\ {\isasymturnstile}\ \isavar{c}{\isasymrbrakk}{\isasymrbrakk}\ {\isasymLongrightarrow}\ \isaconst{gz{\isacharunderscore}{\kern0pt}zder}\ \isavar{Dn}\ \isavar{Ax}\ \isavar{wac}\ \isavar{P}\ \isavar{{\isasymGamma}}\ \isavar{c}}%
}%
\SNIP{Hybrids-Paper-Statements:thm:zd-disjI1-0}{%
\isakeywordONE{thm}\isamarkupfalse%
\ zd{\isacharunderscore}{\kern0pt}disjI{\isadigit{1}}%
\isanewline%
}%
\SNIP{Hybrids-Paper-Statements:thm:zd-disjI1-1}{%
\isa{\isavar{P}\ {\isasymC}{\isasymlbrakk}\isavar{{\isasymGamma}}\ {\isasymturnstile}\ \isavar{a}{\isasymrbrakk}\ {\isasymLongrightarrow}\ \isaconst{gz{\isacharunderscore}{\kern0pt}zder}\ \isavar{Dn}\ \isavar{Ax}\ \isavar{wac}\ \isavar{P}\ \isavar{{\isasymGamma}}\ {\isacharparenleft}{\kern0pt}\isavar{a}\ \isactrlbold {\isasymor}\ \isavar{b}{\isacharparenright}{\kern0pt}}%
}%
\SNIP{Hybrids-Paper-Statements:thm:zd-disjI2-0}{%
\isakeywordONE{thm}\isamarkupfalse%
\ zd{\isacharunderscore}{\kern0pt}disjI{\isadigit{2}}%
\isanewline%
}%
\SNIP{Hybrids-Paper-Statements:thm:zd-disjI2-1}{%
\isa{\isavar{P}\ {\isasymC}{\isasymlbrakk}\isavar{{\isasymGamma}}\ {\isasymturnstile}\ \isavar{b}{\isasymrbrakk}\ {\isasymLongrightarrow}\ \isaconst{gz{\isacharunderscore}{\kern0pt}zder}\ \isavar{Dn}\ \isavar{Ax}\ \isavar{wac}\ \isavar{P}\ \isavar{{\isasymGamma}}\ {\isacharparenleft}{\kern0pt}\isavar{a}\ \isactrlbold {\isasymor}\ \isavar{b}{\isacharparenright}{\kern0pt}}%
}%
\SNIP{Hybrids-Paper-Statements:thm:zd-dnegE-0}{%
\isakeywordONE{thm}\isamarkupfalse%
\ zd{\isacharunderscore}{\kern0pt}dnegE%
\isanewline%
}%
\SNIP{Hybrids-Paper-Statements:thm:zd-dnegE-1}{%
\isa{\isavar{P}\ {\isasymC}{\isasymlbrakk}\isavar{{\isasymGamma}}\ {\isasymturnstile}\ \isactrlbold {\isasymnot}\isactrlbold {\isasymnot}\isavar{a}{\isasymrbrakk}\ {\isasymLongrightarrow}\ \isaconst{gz{\isacharunderscore}{\kern0pt}zder}\ \isavar{Dn}\ \isavar{Ax}\ \isavar{wac}\ \isavar{P}\ \isavar{{\isasymGamma}}\ \isavar{a}}%
}%
\SNIP{Hybrids-Paper-Statements:thm:zd-eq-refl-0}{%
\isakeywordONE{thm}\isamarkupfalse%
\ zd{\isacharunderscore}{\kern0pt}eq{\isacharunderscore}{\kern0pt}refl%
\isanewline%
}%
\SNIP{Hybrids-Paper-Statements:thm:zd-eq-refl-1}{%
\isa{\isaconst{gz{\isacharunderscore}{\kern0pt}zder}\ \isavar{Dn}\ \isavar{Ax}\ \isavar{wac}\ \isavar{P}\ \isavar{{\isasymGamma}}\ {\isacharparenleft}{\kern0pt}\isavar{a}\ \isactrlbold {\isacharequal}{\kern0pt}\ \isavar{a}{\isacharparenright}{\kern0pt}}%
}%
\SNIP{Hybrids-Paper-Statements:thm:zd-eq-subs-0}{%
\isakeywordONE{thm}\isamarkupfalse%
\ zd{\isacharunderscore}{\kern0pt}eq{\isacharunderscore}{\kern0pt}subs%
\isanewline%
}%
\SNIP{Hybrids-Paper-Statements:thm:zd-eq-subs-1}{%
\isa{{\isasymlbrakk}\isavar{P}\ {\isasymC}{\isasymlbrakk}\isavar{{\isasymGamma}}\ {\isasymturnstile}\ \isavar{a}\ \isactrlbold {\isacharequal}{\kern0pt}\ \isavar{b}{\isasymrbrakk}{\isacharsemicolon}{\kern0pt}\ \isavar{P}\ {\isasymC}{\isasymlbrakk}\isavar{{\isasymGamma}}\ {\isasymturnstile}\ {\isacharbrackleft}{\kern0pt}\isavar{i}{\isasymZpinj}\isavar{a}{\isacharbrackright}{\kern0pt}\isavar{c}{\isasymrbrakk}{\isasymrbrakk}\ {\isasymLongrightarrow}\ \isaconst{gz{\isacharunderscore}{\kern0pt}zder}\ \isavar{Dn}\ \isavar{Ax}\ \isavar{wac}\ \isavar{P}\ \isavar{{\isasymGamma}}\ {\isacharparenleft}{\kern0pt}{\isacharbrackleft}{\kern0pt}\isavar{i}{\isasymZpinj}\isavar{b}{\isacharbrackright}{\kern0pt}\isavar{c}{\isacharparenright}{\kern0pt}}%
}%
\SNIP{Hybrids-Paper-Statements:thm:zd-eq-sym-0}{%
\isakeywordONE{thm}\isamarkupfalse%
\ zd{\isacharunderscore}{\kern0pt}eq{\isacharunderscore}{\kern0pt}sym%
\isanewline%
}%
\SNIP{Hybrids-Paper-Statements:thm:zd-eq-sym-1}{%
\isa{\isavar{P}\ {\isasymC}{\isasymlbrakk}\isavar{{\isasymGamma}}\ {\isasymturnstile}\ \isavar{a}\ \isactrlbold {\isacharequal}{\kern0pt}\ \isavar{b}{\isasymrbrakk}\ {\isasymLongrightarrow}\ \isaconst{gz{\isacharunderscore}{\kern0pt}zder}\ \isavar{Dn}\ \isavar{Ax}\ \isavar{wac}\ \isavar{P}\ \isavar{{\isasymGamma}}\ {\isacharparenleft}{\kern0pt}\isavar{b}\ \isactrlbold {\isacharequal}{\kern0pt}\ \isavar{a}{\isacharparenright}{\kern0pt}}%
}%
\SNIP{Hybrids-Paper-Statements:thm:zd-eq-trans-0}{%
\isakeywordONE{thm}\isamarkupfalse%
\ zd{\isacharunderscore}{\kern0pt}eq{\isacharunderscore}{\kern0pt}trans%
\isanewline%
}%
\SNIP{Hybrids-Paper-Statements:thm:zd-eq-trans-1}{%
\isa{{\isasymlbrakk}\isavar{P}\ {\isasymC}{\isasymlbrakk}\isavar{{\isasymGamma}}\ {\isasymturnstile}\ \isavar{a}\ \isactrlbold {\isacharequal}{\kern0pt}\ \isavar{b}{\isasymrbrakk}{\isacharsemicolon}{\kern0pt}\ \isavar{P}\ {\isasymC}{\isasymlbrakk}\isavar{{\isasymGamma}}\ {\isasymturnstile}\ \isavar{b}\ \isactrlbold {\isacharequal}{\kern0pt}\ \isavar{c}{\isasymrbrakk}{\isasymrbrakk}\ {\isasymLongrightarrow}\ \isaconst{gz{\isacharunderscore}{\kern0pt}zder}\ \isavar{Dn}\ \isavar{Ax}\ \isavar{wac}\ \isavar{P}\ \isavar{{\isasymGamma}}\ {\isacharparenleft}{\kern0pt}\isavar{a}\ \isactrlbold {\isacharequal}{\kern0pt}\ \isavar{c}{\isacharparenright}{\kern0pt}}%
}%
\SNIP{Hybrids-Paper-Statements:thm:zd-exE-0}{%
\isakeywordONE{thm}\isamarkupfalse%
\ zd{\isacharunderscore}{\kern0pt}exE%
\isanewline%
}%
\SNIP{Hybrids-Paper-Statements:thm:zd-exE-1}{%
\isa{{\isasymlbrakk}\isavar{P}\ {\isasymC}{\isasymlbrakk}\isavar{{\isasymGamma}}\ {\isasymturnstile}\ \isactrlbold {\isasymnot}\isaconst{trm{\isacharunderscore}{\kern0pt}all{\isacharunderscore}{\kern0pt}prim{\isachardot}{\kern0pt}trmAll}\ {\isadigit{1}}{\isadigit{1}}\ {\isacharparenleft}{\kern0pt}\isactrlbold {\isasymnot}\isavar{b}{\isacharparenright}{\kern0pt}{\isasymrbrakk}{\isacharsemicolon}{\kern0pt}\ \isavar{P}\ {\isasymC}{\isasymlbrakk}\isavar{b}\ {\isasymtriangleright}\ {\isasymupharpoonleft}\isavar{{\isasymGamma}}\ {\isasymturnstile}\ {\isasymupharpoonleft}\isavar{c}{\isasymrbrakk}{\isasymrbrakk}\ {\isasymLongrightarrow}\ \isaconst{gz{\isacharunderscore}{\kern0pt}zder}\ \isavar{Dn}\ \isavar{Ax}\ \isavar{wac}\ \isavar{P}\ \isavar{{\isasymGamma}}\ \isavar{c}}%
}%
\SNIP{Hybrids-Paper-Statements:thm:zd-exI-0}{%
\isakeywordONE{thm}\isamarkupfalse%
\ zd{\isacharunderscore}{\kern0pt}exI%
\isanewline%
}%
\SNIP{Hybrids-Paper-Statements:thm:zd-exI-1}{%
\isa{\isavar{P}\ {\isasymC}{\isasymlbrakk}\isavar{{\isasymGamma}}\ {\isasymturnstile}\ \isaconst{binst}\ \isavar{a}\ \isavar{b}{\isasymrbrakk}\ {\isasymLongrightarrow}\ \isaconst{gz{\isacharunderscore}{\kern0pt}zder}\ \isavar{Dn}\ \isavar{Ax}\ \isavar{wac}\ \isavar{P}\ \isavar{{\isasymGamma}}\ {\isacharparenleft}{\kern0pt}\isactrlbold {\isasymnot}\isaconst{trm{\isacharunderscore}{\kern0pt}all{\isacharunderscore}{\kern0pt}prim{\isachardot}{\kern0pt}trmAll}\ {\isadigit{1}}{\isadigit{1}}\ {\isacharparenleft}{\kern0pt}\isactrlbold {\isasymnot}\isavar{b}{\isacharparenright}{\kern0pt}{\isacharparenright}{\kern0pt}}%
}%
\SNIP{Hybrids-Paper-Statements:thm:zd-hyp-0}{%
\isakeywordONE{thm}\isamarkupfalse%
\ zd{\isacharunderscore}{\kern0pt}hyp%
\isanewline%
}%
\SNIP{Hybrids-Paper-Statements:thm:zd-hyp-1}{%
\isa{\isaconst{gz{\isacharunderscore}{\kern0pt}zder}\ \isavar{Dn}\ \isavar{Ax}\ \isavar{wac}\ \isavar{P}\ {\isacharparenleft}{\kern0pt}\isavar{a}\ {\isasymtriangleright}\ \isavar{{\isasymGamma}}{\isacharparenright}{\kern0pt}\ \isavar{a}}%
}%
\SNIP{Hybrids-Paper-Statements:thm:zd-negI-0}{%
\isakeywordONE{thm}\isamarkupfalse%
\ zd{\isacharunderscore}{\kern0pt}negI%
\isanewline%
}%
\SNIP{Hybrids-Paper-Statements:thm:zd-negI-1}{%
\isa{{\isasymlbrakk}\isavar{P}\ {\isasymC}{\isasymlbrakk}\isavar{a}\ {\isasymtriangleright}\ \isavar{{\isasymGamma}}\ {\isasymturnstile}\ \isavar{b}{\isasymrbrakk}{\isacharsemicolon}{\kern0pt}\ \isavar{P}\ {\isasymC}{\isasymlbrakk}\isavar{a}\ {\isasymtriangleright}\ \isavar{{\isasymGamma}}\ {\isasymturnstile}\ \isactrlbold {\isasymnot}\isavar{b}{\isasymrbrakk}{\isacharsemicolon}{\kern0pt}\ \isavar{Dn}\ \isavar{a}{\isasymrbrakk}\ {\isasymLongrightarrow}\ \isaconst{gz{\isacharunderscore}{\kern0pt}zder}\ \isavar{Dn}\ \isavar{Ax}\ \isavar{wac}\ \isavar{P}\ \isavar{{\isasymGamma}}\ {\isacharparenleft}{\kern0pt}\isactrlbold {\isasymnot}\isavar{a}{\isacharparenright}{\kern0pt}}%
}%
\SNIP{Hybrids-Paper-Statements:thm:zd-subs-0}{%
\isakeywordONE{thm}\isamarkupfalse%
\ zd{\isacharunderscore}{\kern0pt}subs%
\isanewline%
}%
\SNIP{Hybrids-Paper-Statements:thm:zd-subs-1}{%
\isa{\isavar{P}\ {\isasymC}{\isasymlbrakk}\isavar{{\isasymGamma}}\ {\isasymturnstile}\ \isavar{c}{\isasymrbrakk}\ {\isasymLongrightarrow}\ \isaconst{gz{\isacharunderscore}{\kern0pt}zder}\ \isavar{Dn}\ \isavar{Ax}\ \isavar{wac}\ \isavar{P}\ {\isacharparenleft}{\kern0pt}\isavar{M}\ {\isasymdownharpoonright}\ \isavar{{\isasymGamma}}{\isacharparenright}{\kern0pt}\ {\isacharparenleft}{\kern0pt}\isavar{M}\ {\isasymdownharpoonright}\ \isavar{c}{\isacharparenright}{\kern0pt}}%
}%
\SNIP{Hybrids-Paper-Statements:thm:zd-wk1-0}{%
\isakeywordONE{thm}\isamarkupfalse%
\ zd{\isacharunderscore}{\kern0pt}wk{\isadigit{1}}%
\isanewline%
}%
\SNIP{Hybrids-Paper-Statements:thm:zd-wk1-1}{%
\isa{\isavar{P}\ {\isasymC}{\isasymlbrakk}\isavar{{\isasymGamma}}\ {\isasymturnstile}\ \isavar{c}{\isasymrbrakk}\ {\isasymLongrightarrow}\ \isaconst{gz{\isacharunderscore}{\kern0pt}zder}\ \isavar{Dn}\ \isavar{Ax}\ \isavar{wac}\ \isavar{P}\ {\isacharparenleft}{\kern0pt}\isavar{a}\ {\isasymtriangleright}\ \isavar{{\isasymGamma}}{\isacharparenright}{\kern0pt}\ \isavar{c}}%
}%
\SNIP{Hybrids-Paper-Statements:context:hat-full-0}{%
\isakeywordONE{context}\isamarkupfalse%
\ hat{\isacharunderscore}{\kern0pt}full%
}%
\SNIP{Hybrids-Paper-Statements:thm:hat-full-ati-0}{%
\isakeywordONE{thm}\isamarkupfalse%
\ hat{\isacharunderscore}{\kern0pt}full{\isacharunderscore}{\kern0pt}ati%
\isanewline%
}%
\SNIP{Hybrids-Paper-Statements:thm:hat-full-ati-1}{%
\isa{{\isasymlbrakk}\isaconst{wfcW}\ \isafree{W}\ \isavar{{\isasymGamma}}{\isacharsemicolon}{\kern0pt}\ \isavar{{\isasymGamma}}\ {\isasymturnstile}\ \isactrlbold A\ \isactrlbold {\isasymcdot}\ {\isacharparenleft}{\kern0pt}\isactrlbold {\isasymlambda}{\isacharparenleft}{\kern0pt}{\isacharparenleft}{\kern0pt}{\isasymupharpoonleft}\isavar{f}{\isacharparenright}{\kern0pt}\ \isactrlbold {\isasymcdot}\ \isactrlbold v\isactrlsub {\isadigit{0}}\ \isactrlbold B{\isacharparenright}{\kern0pt}{\isacharparenright}{\kern0pt}{\isasymrbrakk}\ {\isasymLongrightarrow}\ \isavar{{\isasymGamma}}\ {\isasymturnstile}\ \isactrlbold A\ \isactrlbold {\isasymcdot}\ \isavar{f}\ \isactrlbold B}%
}%
\SNIP{Hybrids-Paper-Statements:context:hat-kit-0}{%
\isakeywordONE{context}\isamarkupfalse%
\ hat{\isacharunderscore}{\kern0pt}kit%
}%
\SNIP{Hybrids-Paper-Statements:thm:hat-on-inj-0}{%
\isakeywordONE{thm}\isamarkupfalse%
\ hat{\isacharunderscore}{\kern0pt}on{\isacharunderscore}{\kern0pt}inj%
\isanewline%
}%
\SNIP{Hybrids-Paper-Statements:thm:hat-on-inj-1}{%
\isa{{\isasymlbrakk}\isaconst{wfcW}\ \isafree{W}\ \isavar{{\isasymGamma}}{\isacharsemicolon}{\kern0pt}\ \isavar{{\isasymGamma}}\ {\isasymturnstile}\ \isavar{m}\ \isactrlbold N{\isacharsemicolon}{\kern0pt}\ \isavar{{\isasymGamma}}\ {\isasymturnstile}\ \isavar{n}\ \isactrlbold N{\isacharsemicolon}{\kern0pt}\ \isavar{{\isasymGamma}}\ {\isasymturnstile}\ \isafree{sEq}\ {\isacharparenleft}{\kern0pt}\isaconst{hat{\isacharunderscore}{\kern0pt}on}\ \isavar{m}{\isacharparenright}{\kern0pt}\ {\isacharparenleft}{\kern0pt}\isaconst{hat{\isacharunderscore}{\kern0pt}on}\ \isavar{n}{\isacharparenright}{\kern0pt}{\isasymrbrakk}\ {\isasymLongrightarrow}\ \isavar{{\isasymGamma}}\ {\isasymturnstile}\ \isavar{m}\ \isactrlbold {\isacharequal}{\kern0pt}\ \isavar{n}}%
}%
\SNIP{Hybrids-Paper-Statements:context:oga+4-0}{%
\isakeywordONE{context}\isamarkupfalse%
\ oga%
}%
\SNIP{Hybrids-Paper-Statements:thm:hat-oga-cert-unsound-0}{%
\isakeywordONE{thm}\isamarkupfalse%
\ hat{\isacharunderscore}{\kern0pt}oga{\isacharunderscore}{\kern0pt}cert{\isacharunderscore}{\kern0pt}unsound%
\isanewline%
}%
\SNIP{Hybrids-Paper-Statements:thm:hat-oga-cert-unsound-1}{%
\isa{{\isasymlbrakk}{\isasymAnd}\isabound{w}{\isachardot}{\kern0pt}\ \isavar{Tr}\ {\isacharparenleft}{\kern0pt}\isactrlbold A\ \isactrlbold {\isasymcdot}\ \isabound{w}{\isacharparenright}{\kern0pt}\ {\isasymLongrightarrow}\ {\isacharbraceleft}{\kern0pt}{\isacharbar}{\kern0pt}\isactrlbold v\isactrlsub {\isadigit{0}}\ \isactrlbold N{\isacharbar}{\kern0pt}{\isacharbraceright}{\kern0pt}\ {\isasymturnstile}\ {\isacharparenleft}{\kern0pt}{\isasymupharpoonleft}\isabound{w}{\isacharparenright}{\kern0pt}\ \isactrlbold {\isasymcdot}\ \isactrlbold v\isactrlsub {\isadigit{0}}{\isacharsemicolon}{\kern0pt}\ {\isasymAnd}\isabound{w}{\isachardot}{\kern0pt}\ \isavar{Fa}\ {\isacharparenleft}{\kern0pt}\isactrlbold A\ \isactrlbold {\isasymcdot}\ \isabound{w}{\isacharparenright}{\kern0pt}\ {\isasymLongrightarrow}\ {\isasymexists}\isabound{n}{\isachardot}{\kern0pt}\ \isavar{Fa}\ {\isacharparenleft}{\kern0pt}\isabound{w}\ \isactrlbold {\isasymcdot}\ {\isacharparenleft}{\kern0pt}\isactrlbold n\isabound{n}{\isacharparenright}{\kern0pt}{\isacharparenright}{\kern0pt}{\isacharsemicolon}{\kern0pt}\ {\isasymAnd}\isabound{a}\ \isabound{b}{\isachardot}{\kern0pt}\ \isavar{Tr}\ {\isacharparenleft}{\kern0pt}\isabound{a}\ \isactrlbold {\isasymor}\ \isabound{b}{\isacharparenright}{\kern0pt}\ {\isasymLongrightarrow}\ \isavar{Tr}\ \isabound{a}\ {\isasymor}\ \isavar{Tr}\ \isabound{b}{\isacharsemicolon}{\kern0pt}\ {\isasymAnd}\isabound{a}{\isachardot}{\kern0pt}\ \isavar{Tr}\ {\isacharparenleft}{\kern0pt}\isactrlbold {\isasymnot}\isabound{a}{\isacharparenright}{\kern0pt}\ {\isasymLongrightarrow}\ \isavar{Fa}\ \isabound{a}{\isacharsemicolon}{\kern0pt}\ {\isasymAnd}\isabound{t}{\isachardot}{\kern0pt}\ \isavar{Fa}\ \isabound{t}\ {\isasymLongrightarrow}\ {\isasymnot}\ \isavar{Tr}\ \isabound{t}{\isacharsemicolon}{\kern0pt}\ {\isasymAnd}\isabound{c}{\isachardot}{\kern0pt}\ \isaconst{prf{\isacharunderscore}{\kern0pt}derives{\isachardot}{\kern0pt}entails}\ \isaconst{rga{\isachardot}{\kern0pt}derives}\ {\isasymemptyset}\ \isabound{c}\ {\isasymLongrightarrow}\ \isavar{Tr}\ \isabound{c}{\isasymrbrakk}\ {\isasymLongrightarrow}\ {\isasymexists}\isabound{c}{\isachardot}{\kern0pt}\ \isaconst{wft}\ \isabound{c}\ {\isasymand}\ \isaconst{Syntax{\isacharunderscore}{\kern0pt}Term{\isachardot}{\kern0pt}closed}\ \isabound{c}\ {\isasymand}\ {\isasymemptyset}\ {\isasymturnstile}\ \isabound{c}\ {\isasymand}\ {\isasymnot}\ \isavar{Tr}\ \isabound{c}}%
}%
\SNIP{Hybrids-Paper-Statements:thm:hat-oga-cert-unsound-witness-0}{%
\isakeywordONE{thm}\isamarkupfalse%
\ hat{\isacharunderscore}{\kern0pt}oga{\isacharunderscore}{\kern0pt}cert{\isacharunderscore}{\kern0pt}unsound{\isacharunderscore}{\kern0pt}witness%
\isanewline%
}%
\SNIP{Hybrids-Paper-Statements:thm:hat-oga-cert-unsound-witness-1}{%
\isa{{\isasymlbrakk}{\isasymAnd}\isabound{w}{\isachardot}{\kern0pt}\ \isavar{Tr}\ {\isacharparenleft}{\kern0pt}\isactrlbold A\ \isactrlbold {\isasymcdot}\ \isabound{w}{\isacharparenright}{\kern0pt}\ {\isasymLongrightarrow}\ {\isacharbraceleft}{\kern0pt}{\isacharbar}{\kern0pt}\isactrlbold v\isactrlsub {\isadigit{0}}\ \isactrlbold N{\isacharbar}{\kern0pt}{\isacharbraceright}{\kern0pt}\ {\isasymturnstile}\ {\isacharparenleft}{\kern0pt}{\isasymupharpoonleft}\isabound{w}{\isacharparenright}{\kern0pt}\ \isactrlbold {\isasymcdot}\ \isactrlbold v\isactrlsub {\isadigit{0}}{\isacharsemicolon}{\kern0pt}\ {\isasymAnd}\isabound{w}{\isachardot}{\kern0pt}\ \isavar{Fa}\ {\isacharparenleft}{\kern0pt}\isactrlbold A\ \isactrlbold {\isasymcdot}\ \isabound{w}{\isacharparenright}{\kern0pt}\ {\isasymLongrightarrow}\ {\isasymexists}\isabound{n}{\isachardot}{\kern0pt}\ \isavar{Fa}\ {\isacharparenleft}{\kern0pt}\isabound{w}\ \isactrlbold {\isasymcdot}\ {\isacharparenleft}{\kern0pt}\isactrlbold n\isabound{n}{\isacharparenright}{\kern0pt}{\isacharparenright}{\kern0pt}{\isacharsemicolon}{\kern0pt}\ {\isasymAnd}\isabound{a}\ \isabound{b}{\isachardot}{\kern0pt}\ \isavar{Tr}\ {\isacharparenleft}{\kern0pt}\isabound{a}\ \isactrlbold {\isasymor}\ \isabound{b}{\isacharparenright}{\kern0pt}\ {\isasymLongrightarrow}\ \isavar{Tr}\ \isabound{a}\ {\isasymor}\ \isavar{Tr}\ \isabound{b}{\isacharsemicolon}{\kern0pt}\ {\isasymAnd}\isabound{a}{\isachardot}{\kern0pt}\ \isavar{Tr}\ {\isacharparenleft}{\kern0pt}\isactrlbold {\isasymnot}\isabound{a}{\isacharparenright}{\kern0pt}\ {\isasymLongrightarrow}\ \isavar{Fa}\ \isabound{a}{\isacharsemicolon}{\kern0pt}\ {\isasymAnd}\isabound{t}{\isachardot}{\kern0pt}\ \isavar{Fa}\ \isabound{t}\ {\isasymLongrightarrow}\ {\isasymnot}\ \isavar{Tr}\ \isabound{t}{\isacharsemicolon}{\kern0pt}\ {\isasymAnd}\isabound{c}{\isachardot}{\kern0pt}\ \isaconst{prf{\isacharunderscore}{\kern0pt}derives{\isachardot}{\kern0pt}entails}\ \isaconst{rga{\isachardot}{\kern0pt}derives}\ {\isasymemptyset}\ \isabound{c}\ {\isasymLongrightarrow}\ \isavar{Tr}\ \isabound{c}{\isasymrbrakk}\ {\isasymLongrightarrow}\ {\isasymexists}\isabound{x}{\isachardot}{\kern0pt}\ \isabound{x}\ {\isasymin}\ {\isacharminus}{\kern0pt}\ \isaconst{diagK}\ {\isasymand}\ {\isasymemptyset}\ {\isasymturnstile}\ \isactrlbold A\ \isactrlbold {\isasymcdot}\ \isaconst{rga{\isachardot}{\kern0pt}ofam}\ \isabound{x}\ \isactrlbold B\ {\isasymand}\ {\isasymnot}\ \isavar{Tr}\ {\isacharparenleft}{\kern0pt}\isactrlbold A\ \isactrlbold {\isasymcdot}\ \isaconst{rga{\isachardot}{\kern0pt}ofam}\ \isabound{x}\ \isactrlbold B{\isacharparenright}{\kern0pt}\ {\isasymor}\ \isabound{x}\ {\isasymnotin}\ {\isacharminus}{\kern0pt}\ \isaconst{diagK}\ {\isasymand}\ {\isasymemptyset}\ {\isasymturnstile}\ \isaconst{rga{\isachardot}{\kern0pt}ouniv}\ \isabound{x}\ {\isasymand}\ {\isasymnot}\ \isavar{Tr}\ {\isacharparenleft}{\kern0pt}\isaconst{rga{\isachardot}{\kern0pt}ouniv}\ \isabound{x}{\isacharparenright}{\kern0pt}}%
}%
\SNIP{Hybrids-Paper-Statements:thm:hat-oga-into-0}{%
\isakeywordONE{thm}\isamarkupfalse%
\ hat{\isacharunderscore}{\kern0pt}oga{\isacharunderscore}{\kern0pt}into%
\isanewline%
}%
\SNIP{Hybrids-Paper-Statements:thm:hat-oga-into-1}{%
\isa{{\isasymlbrakk}\isaconst{gcalc{\isacharunderscore}{\kern0pt}sig}\ \isavar{Ws}\ \isavar{Hs}\ \isavar{E}{\isacharsemicolon}{\kern0pt}\ {\isasymAnd}\isabound{{\isasymGamma}}\ \isabound{u}{\isachardot}{\kern0pt}\ {\isasymlbrakk}\isaconst{wfc}\ \isabound{{\isasymGamma}}{\isacharsemicolon}{\kern0pt}\ \isavar{E}\ \isabound{{\isasymGamma}}\ {\isacharparenleft}{\kern0pt}\isactrlbold A\ \isactrlbold {\isasymcdot}\ {\isacharparenleft}{\kern0pt}\isactrlbold {\isasymlambda}{\isacharparenleft}{\kern0pt}{\isacharparenleft}{\kern0pt}{\isasymupharpoonleft}\isabound{u}{\isacharparenright}{\kern0pt}\ \isactrlbold {\isasymcdot}\ \isactrlbold v\isactrlsub {\isadigit{0}}\ \isactrlbold B{\isacharparenright}{\kern0pt}{\isacharparenright}{\kern0pt}{\isacharparenright}{\kern0pt}{\isasymrbrakk}\ {\isasymLongrightarrow}\ \isavar{E}\ \isabound{{\isasymGamma}}\ {\isacharparenleft}{\kern0pt}\isactrlbold A\ \isactrlbold {\isasymcdot}\ \isabound{u}\ \isactrlbold B{\isacharparenright}{\kern0pt}{\isacharsemicolon}{\kern0pt}\ \isavar{{\isasymGamma}}\ {\isasymturnstile}\ \isavar{c}{\isasymrbrakk}\ {\isasymLongrightarrow}\ \isavar{E}\ \isavar{{\isasymGamma}}\ \isavar{c}}%
}%
\SNIP{Hybrids-Paper-Statements:thm:hat-oga-not-cert-sound-0}{%
\isakeywordONE{thm}\isamarkupfalse%
\ hat{\isacharunderscore}{\kern0pt}oga{\isacharunderscore}{\kern0pt}not{\isacharunderscore}{\kern0pt}cert{\isacharunderscore}{\kern0pt}sound%
\isanewline%
}%
\SNIP{Hybrids-Paper-Statements:thm:hat-oga-not-cert-sound-1}{%
\isa{{\isasymlbrakk}{\isasymAnd}\isabound{w}{\isachardot}{\kern0pt}\ \isavar{Tr}\ {\isacharparenleft}{\kern0pt}\isactrlbold A\ \isactrlbold {\isasymcdot}\ \isabound{w}{\isacharparenright}{\kern0pt}\ {\isasymLongrightarrow}\ {\isacharbraceleft}{\kern0pt}{\isacharbar}{\kern0pt}\isactrlbold v\isactrlsub {\isadigit{0}}\ \isactrlbold N{\isacharbar}{\kern0pt}{\isacharbraceright}{\kern0pt}\ {\isasymturnstile}\ {\isacharparenleft}{\kern0pt}{\isasymupharpoonleft}\isabound{w}{\isacharparenright}{\kern0pt}\ \isactrlbold {\isasymcdot}\ \isactrlbold v\isactrlsub {\isadigit{0}}{\isacharsemicolon}{\kern0pt}\ {\isasymAnd}\isabound{w}{\isachardot}{\kern0pt}\ \isavar{Fa}\ {\isacharparenleft}{\kern0pt}\isactrlbold A\ \isactrlbold {\isasymcdot}\ \isabound{w}{\isacharparenright}{\kern0pt}\ {\isasymLongrightarrow}\ {\isasymexists}\isabound{n}{\isachardot}{\kern0pt}\ \isavar{Fa}\ {\isacharparenleft}{\kern0pt}\isabound{w}\ \isactrlbold {\isasymcdot}\ {\isacharparenleft}{\kern0pt}\isactrlbold n\isabound{n}{\isacharparenright}{\kern0pt}{\isacharparenright}{\kern0pt}{\isacharsemicolon}{\kern0pt}\ {\isasymAnd}\isabound{a}\ \isabound{b}{\isachardot}{\kern0pt}\ \isavar{Tr}\ {\isacharparenleft}{\kern0pt}\isabound{a}\ \isactrlbold {\isasymor}\ \isabound{b}{\isacharparenright}{\kern0pt}\ {\isasymLongrightarrow}\ \isavar{Tr}\ \isabound{a}\ {\isasymor}\ \isavar{Tr}\ \isabound{b}{\isacharsemicolon}{\kern0pt}\ {\isasymAnd}\isabound{a}{\isachardot}{\kern0pt}\ \isavar{Tr}\ {\isacharparenleft}{\kern0pt}\isactrlbold {\isasymnot}\isabound{a}{\isacharparenright}{\kern0pt}\ {\isasymLongrightarrow}\ \isavar{Fa}\ \isabound{a}{\isacharsemicolon}{\kern0pt}\ {\isasymAnd}\isabound{t}{\isachardot}{\kern0pt}\ \isavar{Fa}\ \isabound{t}\ {\isasymLongrightarrow}\ {\isasymnot}\ \isavar{Tr}\ \isabound{t}{\isasymrbrakk}\ {\isasymLongrightarrow}\ {\isasymnot}\ {\isacharparenleft}{\kern0pt}{\isasymforall}\isabound{c}{\isachardot}{\kern0pt}\ {\isasymemptyset}\ {\isasymturnstile}\ \isabound{c}\ {\isasymlongrightarrow}\ \isavar{Tr}\ \isabound{c}{\isacharparenright}{\kern0pt}}%
}%
\SNIP{Hybrids-Paper-Statements:thm:hat-oga-valid-into-0}{%
\isakeywordONE{thm}\isamarkupfalse%
\ hat{\isacharunderscore}{\kern0pt}oga{\isacharunderscore}{\kern0pt}valid{\isacharunderscore}{\kern0pt}into%
\isanewline%
}%
\SNIP{Hybrids-Paper-Statements:thm:hat-oga-valid-into-1}{%
\isa{{\isasymlbrakk}\isaconst{gcalc{\isacharunderscore}{\kern0pt}sig}\ \isavar{Ws}\ \isavar{Hs}\ \isavar{E}{\isacharsemicolon}{\kern0pt}\ {\isasymAnd}\isabound{{\isasymGamma}}\ \isabound{u}{\isachardot}{\kern0pt}\ {\isasymlbrakk}\isaconst{wfc}\ \isabound{{\isasymGamma}}{\isacharsemicolon}{\kern0pt}\ \isavar{E}\ \isabound{{\isasymGamma}}\ {\isacharparenleft}{\kern0pt}\isactrlbold A\ \isactrlbold {\isasymcdot}\ {\isacharparenleft}{\kern0pt}\isactrlbold {\isasymlambda}{\isacharparenleft}{\kern0pt}{\isacharparenleft}{\kern0pt}{\isasymupharpoonleft}\isabound{u}{\isacharparenright}{\kern0pt}\ \isactrlbold {\isasymcdot}\ \isactrlbold v\isactrlsub {\isadigit{0}}\ \isactrlbold B{\isacharparenright}{\kern0pt}{\isacharparenright}{\kern0pt}{\isacharparenright}{\kern0pt}{\isasymrbrakk}\ {\isasymLongrightarrow}\ \isavar{E}\ \isabound{{\isasymGamma}}\ {\isacharparenleft}{\kern0pt}\isactrlbold A\ \isactrlbold {\isasymcdot}\ \isabound{u}\ \isactrlbold B{\isacharparenright}{\kern0pt}{\isacharsemicolon}{\kern0pt}\ \isaconst{valid}\ \isavar{P}{\isacharsemicolon}{\kern0pt}\ \isavar{P}\ {\isasymC}{\isasymlbrakk}\isavar{H}\ {\isasymturnstile}\ \isavar{c}{\isasymrbrakk}{\isasymrbrakk}\ {\isasymLongrightarrow}\ \isavar{E}\ {\isacharparenleft}{\kern0pt}\isaconst{ffilter}\ \isaconst{wft}\ \isavar{H}{\isacharparenright}{\kern0pt}\ \isavar{c}}%
}%
\SNIP{Hybrids-Paper-Statements:thm:gpg-codeval-N-oga-0}{%
\isakeywordONE{thm}\isamarkupfalse%
\ gpg{\isacharunderscore}{\kern0pt}codeval{\isacharunderscore}{\kern0pt}N{\isacharunderscore}{\kern0pt}oga%
\isanewline%
}%
\SNIP{Hybrids-Paper-Statements:thm:gpg-codeval-N-oga-1}{%
\isa{\isaconst{gml{\isacharunderscore}{\kern0pt}der}\ {\isacharparenleft}{\kern0pt}\isaconst{JEl}\ {\isacharbrackleft}{\kern0pt}{\isacharbrackright}{\kern0pt}\ \isavar{c}\ \isaconst{gmlNat}{\isacharparenright}{\kern0pt}\ {\isasymLongrightarrow}\ {\isasymexists}{\isacharbang}{\kern0pt}\isabound{n}{\isachardot}{\kern0pt}\ \isaconst{prf{\isacharunderscore}{\kern0pt}derives{\isachardot}{\kern0pt}entails}\ \isaconst{rga{\isachardot}{\kern0pt}derives}\ {\isasymemptyset}\ {\isacharparenleft}{\kern0pt}\isaconst{rga{\isachardot}{\kern0pt}cmVal}\ {\isacharparenleft}{\kern0pt}\isaconst{rga{\isachardot}{\kern0pt}gmkC}\ {\isacharparenleft}{\kern0pt}\isaconst{gms{\isacharunderscore}{\kern0pt}erO}\ \isavar{c}{\isacharparenright}{\kern0pt}\ {\isacharbrackleft}{\kern0pt}{\isacharbrackright}{\kern0pt}{\isacharparenright}{\kern0pt}\ {\isacharparenleft}{\kern0pt}\isactrlbold n\isabound{n}{\isacharparenright}{\kern0pt}{\isacharparenright}{\kern0pt}}%
}%
\SNIP{Hybrids-Paper-Statements:thm:gpg-codeval-fun-oga-0}{%
\isakeywordONE{thm}\isamarkupfalse%
\ gpg{\isacharunderscore}{\kern0pt}codeval{\isacharunderscore}{\kern0pt}fun{\isacharunderscore}{\kern0pt}oga%
\isanewline%
}%
\SNIP{Hybrids-Paper-Statements:thm:gpg-codeval-fun-oga-1}{%
\isa{\isaconst{gml{\isacharunderscore}{\kern0pt}der}\ {\isacharparenleft}{\kern0pt}\isaconst{JEl}\ {\isacharbrackleft}{\kern0pt}{\isacharbrackright}{\kern0pt}\ \isavar{f}\ \isaconst{gpg{\isacharunderscore}{\kern0pt}ctl{\isacharunderscore}{\kern0pt}PiNN}{\isacharparenright}{\kern0pt}\ {\isasymLongrightarrow}\ {\isasymexists}{\isacharbang}{\kern0pt}\isabound{n}{\isachardot}{\kern0pt}\ \isaconst{prf{\isacharunderscore}{\kern0pt}derives{\isachardot}{\kern0pt}entails}\ \isaconst{rga{\isachardot}{\kern0pt}derives}\ {\isasymemptyset}\ {\isacharparenleft}{\kern0pt}\isaconst{rga{\isachardot}{\kern0pt}cmVal}\ {\isacharparenleft}{\kern0pt}\isaconst{rga{\isachardot}{\kern0pt}cmApp}\ {\isacharparenleft}{\kern0pt}\isaconst{rga{\isachardot}{\kern0pt}gmkC}\ {\isacharparenleft}{\kern0pt}\isaconst{gms{\isacharunderscore}{\kern0pt}erO}\ \isavar{f}{\isacharparenright}{\kern0pt}\ {\isacharbrackleft}{\kern0pt}{\isacharbrackright}{\kern0pt}{\isacharparenright}{\kern0pt}\ {\isacharparenleft}{\kern0pt}\isaconst{rga{\isachardot}{\kern0pt}cmNum}\ {\isacharparenleft}{\kern0pt}\isactrlbold n\isavar{m}{\isacharparenright}{\kern0pt}{\isacharparenright}{\kern0pt}{\isacharparenright}{\kern0pt}\ {\isacharparenleft}{\kern0pt}\isactrlbold n\isabound{n}{\isacharparenright}{\kern0pt}{\isacharparenright}{\kern0pt}}%
}%
\SNIP{Hybrids-Paper-Statements:thm:gpg-ctl-T-codeval-oga-0}{%
\isakeywordONE{thm}\isamarkupfalse%
\ gpg{\isacharunderscore}{\kern0pt}ctl{\isacharunderscore}{\kern0pt}T{\isacharunderscore}{\kern0pt}codeval{\isacharunderscore}{\kern0pt}oga%
\isanewline%
}%
\SNIP{Hybrids-Paper-Statements:thm:gpg-ctl-T-codeval-oga-1}{%
\isa{{\isacharparenleft}{\kern0pt}THE\ \isabound{n}{\isachardot}{\kern0pt}\ {\isasymemptyset}\ {\isasymturnstile}\ \isaconst{rga{\isachardot}{\kern0pt}cmVal}\ {\isacharparenleft}{\kern0pt}\isaconst{rga{\isachardot}{\kern0pt}gmkC}\ {\isacharparenleft}{\kern0pt}\isaconst{gms{\isacharunderscore}{\kern0pt}erO}\ \isaconst{gpg{\isacharunderscore}{\kern0pt}ctl{\isacharunderscore}{\kern0pt}T}{\isacharparenright}{\kern0pt}\ {\isacharbrackleft}{\kern0pt}{\isacharbrackright}{\kern0pt}{\isacharparenright}{\kern0pt}\ {\isacharparenleft}{\kern0pt}\isactrlbold n\isabound{n}{\isacharparenright}{\kern0pt}{\isacharparenright}{\kern0pt}\ {\isacharequal}{\kern0pt}\ {\isadigit{2}}}%
}%
\SNIP{Hybrids-Paper-Statements:thm:gpg-ctl-T-wrong-oga-0}{%
\isakeywordONE{thm}\isamarkupfalse%
\ gpg{\isacharunderscore}{\kern0pt}ctl{\isacharunderscore}{\kern0pt}T{\isacharunderscore}{\kern0pt}wrong{\isacharunderscore}{\kern0pt}oga%
\isanewline%
}%
\SNIP{Hybrids-Paper-Statements:thm:gpg-ctl-T-wrong-oga-1}{%
\isa{{\isasymnot}\ \isaconst{gml{\isacharunderscore}{\kern0pt}der}\ {\isacharparenleft}{\kern0pt}\isaconst{JElEq}\ {\isacharbrackleft}{\kern0pt}{\isacharbrackright}{\kern0pt}\ \isaconst{gpg{\isacharunderscore}{\kern0pt}ctl{\isacharunderscore}{\kern0pt}T}\ {\isacharparenleft}{\kern0pt}\isaconst{gmlSuc}\ \isaconst{gmlZero}{\isacharparenright}{\kern0pt}\ \isaconst{gmlNat}{\isacharparenright}{\kern0pt}}%
}%
\SNIP{Hybrids-Paper-Statements:thm:entails-embed-0}{%
\isakeywordONE{thm}\isamarkupfalse%
\ entails{\isacharunderscore}{\kern0pt}embed%
\isanewline%
}%
\SNIP{Hybrids-Paper-Statements:thm:entails-embed-1}{%
\isa{\isaconst{prf{\isacharunderscore}{\kern0pt}derives{\isachardot}{\kern0pt}entails}\ \isaconst{rga{\isachardot}{\kern0pt}derives}\ \isavar{{\isasymGamma}}\ \isavar{c}\ {\isasymLongrightarrow}\ \isavar{{\isasymGamma}}\ {\isasymturnstile}\ \isavar{c}}%
}%
\SNIP{Hybrids-Paper-Statements:thm:oga-entails-re-0}{%
\isakeywordONE{thm}\isamarkupfalse%
\ oga{\isacharunderscore}{\kern0pt}entails{\isacharunderscore}{\kern0pt}re%
\isanewline%
}%
\SNIP{Hybrids-Paper-Statements:thm:oga-entails-re-1}{%
\isa{\isaconst{renp}\ {\isacharparenleft}{\kern0pt}{\isasymlambda}\isabound{z}{\isachardot}{\kern0pt}\ \isaconst{decode}\ {\isacharparenleft}{\kern0pt}\isaconst{cpx}\ \isabound{z}{\isacharparenright}{\kern0pt}\ {\isasymturnstile}\ \isaconst{decode}\ {\isacharparenleft}{\kern0pt}\isaconst{cpy}\ \isabound{z}{\isacharparenright}{\kern0pt}{\isacharparenright}{\kern0pt}}%
}%
\SNIP{Hybrids-Paper-Statements:thm:omega-sound-0}{%
\isakeywordONE{thm}\isamarkupfalse%
\ omega{\isacharunderscore}{\kern0pt}sound%
\isanewline%
}%
\SNIP{Hybrids-Paper-Statements:thm:omega-sound-1}{%
\isa{{\isasymlbrakk}\isavar{{\isasymGamma}}\ {\isasymturnstile}\ \isavar{c}{\isacharsemicolon}{\kern0pt}\ \isaconst{wfc}\ \isavar{{\isasymGamma}}{\isacharsemicolon}{\kern0pt}\ {\isasymAnd}\isabound{g}{\isachardot}{\kern0pt}\ \isabound{g}\ {\isacharbar}{\kern0pt}{\isasymin}{\isacharbar}{\kern0pt}\ \isavar{{\isasymGamma}}\ {\isasymLongrightarrow}\ \isaconst{rga{\isachardot}{\kern0pt}omv}\ \isabound{g}\ {\isasymlbrace}\isaconst{True}{\isasymrbrace}{\isasymrbrakk}\ {\isasymLongrightarrow}\ \isaconst{rga{\isachardot}{\kern0pt}omv}\ \isavar{c}\ {\isasymlbrace}\isaconst{True}{\isasymrbrace}}%
}%
\SNIP{Hybrids-Paper-Statements:thm:omega-sound0-0}{%
\isakeywordONE{thm}\isamarkupfalse%
\ omega{\isacharunderscore}{\kern0pt}sound{\isadigit{0}}%
\isanewline%
}%
\SNIP{Hybrids-Paper-Statements:thm:omega-sound0-1}{%
\isa{{\isasymemptyset}\ {\isasymturnstile}\ \isavar{c}\ {\isasymLongrightarrow}\ \isaconst{rga{\isachardot}{\kern0pt}omv}\ \isavar{c}\ {\isasymlbrace}\isaconst{True}{\isasymrbrace}}%
}%
\SNIP{Hybrids-Paper-Statements:thm:ir-allE+1-0}{%
\isakeywordONE{thm}\isamarkupfalse%
\ ir{\isacharunderscore}{\kern0pt}allE%
\isanewline%
}%
\SNIP{Hybrids-Paper-Statements:thm:ir-allE+1-1}{%
\isa{{\isasymlbrakk}\isavar{{\isasymGamma}}\ {\isasymturnstile}\ \isactrlbold A\ \isactrlbold {\isasymcdot}\ \isavar{f}{\isacharsemicolon}{\kern0pt}\ \isavar{{\isasymGamma}}\ {\isasymturnstile}\ \isavar{a}\ \isactrlbold N{\isasymrbrakk}\ {\isasymLongrightarrow}\ \isavar{{\isasymGamma}}\ {\isasymturnstile}\ \isavar{f}\ \isactrlbold {\isasymcdot}\ \isavar{a}}%
}%
\SNIP{Hybrids-Paper-Statements:thm:ir-allI+1-0}{%
\isakeywordONE{thm}\isamarkupfalse%
\ ir{\isacharunderscore}{\kern0pt}allI%
\isanewline%
}%
\SNIP{Hybrids-Paper-Statements:thm:ir-allI+1-1}{%
\isa{\isactrlbold v\isactrlsub {\isadigit{0}}\ \isactrlbold N\ {\isasymtriangleright}\ {\isasymupharpoonleft}\isavar{{\isasymGamma}}\ {\isasymturnstile}\ {\isacharparenleft}{\kern0pt}{\isasymupharpoonleft}\isavar{f}{\isacharparenright}{\kern0pt}\ \isactrlbold {\isasymcdot}\ \isactrlbold v\isactrlsub {\isadigit{0}}\ {\isasymLongrightarrow}\ \isavar{{\isasymGamma}}\ {\isasymturnstile}\ \isactrlbold A\ \isactrlbold {\isasymcdot}\ \isavar{f}}%
}%
\SNIP{Hybrids-Paper-Statements:thm:ir-allI-open+1-0}{%
\isakeywordONE{thm}\isamarkupfalse%
\ ir{\isacharunderscore}{\kern0pt}allI{\isacharunderscore}{\kern0pt}open%
\isanewline%
}%
\SNIP{Hybrids-Paper-Statements:thm:ir-allI-open+1-1}{%
\isa{\isactrlbold v\isactrlsub {\isadigit{0}}\ \isactrlbold N\ {\isasymtriangleright}\ {\isasymupharpoonleft}\isavar{{\isasymGamma}}\ {\isasymturnstile}\ \isavar{c}\ {\isasymLongrightarrow}\ \isavar{{\isasymGamma}}\ {\isasymturnstile}\ \isactrlbold A\ \isactrlbold {\isasymcdot}\ {\isacharparenleft}{\kern0pt}\isactrlbold {\isasymlambda}\isavar{c}{\isacharparenright}{\kern0pt}}%
}%
\SNIP{Hybrids-Paper-Statements:thm:ir-allTI+1-0}{%
\isakeywordONE{thm}\isamarkupfalse%
\ ir{\isacharunderscore}{\kern0pt}allTI%
\isanewline%
}%
\SNIP{Hybrids-Paper-Statements:thm:ir-allTI+1-1}{%
\isa{\isavar{{\isasymGamma}}\ {\isasymturnstile}\ \isactrlbold A\ \isactrlbold {\isasymcdot}\ {\isacharparenleft}{\kern0pt}\isactrlbold {\isasymlambda}{\isacharparenleft}{\kern0pt}{\isacharparenleft}{\kern0pt}{\isasymupharpoonleft}\isavar{u}{\isacharparenright}{\kern0pt}\ \isactrlbold {\isasymcdot}\ \isactrlbold v\isactrlsub {\isadigit{0}}\ \isactrlbold B{\isacharparenright}{\kern0pt}{\isacharparenright}{\kern0pt}\ {\isasymLongrightarrow}\ \isavar{{\isasymGamma}}\ {\isasymturnstile}\ \isactrlbold A\ \isactrlbold {\isasymcdot}\ \isavar{u}\ \isactrlbold B}%
}%
\SNIP{Hybrids-Paper-Statements:thm:ir-allTI-open+1-0}{%
\isakeywordONE{thm}\isamarkupfalse%
\ ir{\isacharunderscore}{\kern0pt}allTI{\isacharunderscore}{\kern0pt}open%
\isanewline%
}%
\SNIP{Hybrids-Paper-Statements:thm:ir-allTI-open+1-1}{%
\isa{\isactrlbold v\isactrlsub {\isadigit{0}}\ \isactrlbold N\ {\isasymtriangleright}\ {\isasymupharpoonleft}\isavar{{\isasymGamma}}\ {\isasymturnstile}\ \isavar{c}\ \isactrlbold B\ {\isasymLongrightarrow}\ \isavar{{\isasymGamma}}\ {\isasymturnstile}\ \isactrlbold A\ \isactrlbold {\isasymcdot}\ {\isacharparenleft}{\kern0pt}\isactrlbold {\isasymlambda}\isavar{c}{\isacharparenright}{\kern0pt}\ \isactrlbold B}%
}%
\SNIP{Hybrids-Paper-Statements:thm:ir-boolI+1-0}{%
\isakeywordONE{thm}\isamarkupfalse%
\ ir{\isacharunderscore}{\kern0pt}boolI%
\isanewline%
}%
\SNIP{Hybrids-Paper-Statements:thm:ir-boolI+1-1}{%
\isa{\isavar{{\isasymGamma}}\ {\isasymturnstile}\ \isavar{a}\ \isactrlbold {\isasymor}\ \isactrlbold {\isasymnot}\isavar{a}\ {\isasymLongrightarrow}\ \isavar{{\isasymGamma}}\ {\isasymturnstile}\ \isavar{a}\ \isactrlbold B}%
}%
\SNIP{Hybrids-Paper-Statements:thm:ir-conv+1-0}{%
\isakeywordONE{thm}\isamarkupfalse%
\ ir{\isacharunderscore}{\kern0pt}conv%
\isanewline%
}%
\SNIP{Hybrids-Paper-Statements:thm:ir-conv+1-1}{%
\isa{{\isasymlbrakk}\isavar{{\isasymGamma}}\ {\isasymturnstile}\ \isavar{c{\isacharprime}{\kern0pt}}{\isacharsemicolon}{\kern0pt}\ \isaconst{hstep}\ \isavar{c}\ \isavar{c{\isacharprime}{\kern0pt}}{\isasymrbrakk}\ {\isasymLongrightarrow}\ \isavar{{\isasymGamma}}\ {\isasymturnstile}\ \isavar{c}}%
}%
\SNIP{Hybrids-Paper-Statements:thm:ir-convE+1-0}{%
\isakeywordONE{thm}\isamarkupfalse%
\ ir{\isacharunderscore}{\kern0pt}convE%
\isanewline%
}%
\SNIP{Hybrids-Paper-Statements:thm:ir-convE+1-1}{%
\isa{{\isasymlbrakk}\isavar{{\isasymGamma}}\ {\isasymturnstile}\ \isavar{c}{\isacharsemicolon}{\kern0pt}\ \isaconst{hstep}\ \isavar{c}\ \isavar{c{\isacharprime}{\kern0pt}}{\isasymrbrakk}\ {\isasymLongrightarrow}\ \isavar{{\isasymGamma}}\ {\isasymturnstile}\ \isavar{c{\isacharprime}{\kern0pt}}}%
}%
\SNIP{Hybrids-Paper-Statements:thm:ir-conv-neg+1-0}{%
\isakeywordONE{thm}\isamarkupfalse%
\ ir{\isacharunderscore}{\kern0pt}conv{\isacharunderscore}{\kern0pt}neg%
\isanewline%
}%
\SNIP{Hybrids-Paper-Statements:thm:ir-conv-neg+1-1}{%
\isa{{\isasymlbrakk}\isavar{{\isasymGamma}}\ {\isasymturnstile}\ \isactrlbold {\isasymnot}\isavar{c{\isacharprime}{\kern0pt}}{\isacharsemicolon}{\kern0pt}\ \isaconst{hstep}\ \isavar{c}\ \isavar{c{\isacharprime}{\kern0pt}}{\isasymrbrakk}\ {\isasymLongrightarrow}\ \isavar{{\isasymGamma}}\ {\isasymturnstile}\ \isactrlbold {\isasymnot}\isavar{c}}%
}%
\SNIP{Hybrids-Paper-Statements:thm:ir-conv-negE+1-0}{%
\isakeywordONE{thm}\isamarkupfalse%
\ ir{\isacharunderscore}{\kern0pt}conv{\isacharunderscore}{\kern0pt}negE%
\isanewline%
}%
\SNIP{Hybrids-Paper-Statements:thm:ir-conv-negE+1-1}{%
\isa{{\isasymlbrakk}\isavar{{\isasymGamma}}\ {\isasymturnstile}\ \isactrlbold {\isasymnot}\isavar{c}{\isacharsemicolon}{\kern0pt}\ \isaconst{hstep}\ \isavar{c}\ \isavar{c{\isacharprime}{\kern0pt}}{\isasymrbrakk}\ {\isasymLongrightarrow}\ \isavar{{\isasymGamma}}\ {\isasymturnstile}\ \isactrlbold {\isasymnot}\isavar{c{\isacharprime}{\kern0pt}}}%
}%
\SNIP{Hybrids-Paper-Statements:thm:ir-cut+1-0}{%
\isakeywordONE{thm}\isamarkupfalse%
\ ir{\isacharunderscore}{\kern0pt}cut%
\isanewline%
}%
\SNIP{Hybrids-Paper-Statements:thm:ir-cut+1-1}{%
\isa{{\isasymlbrakk}\isavar{{\isasymGamma}}\ {\isasymturnstile}\ \isavar{a}{\isacharsemicolon}{\kern0pt}\ \isavar{a}\ {\isasymtriangleright}\ \isavar{{\isasymGamma}}\ {\isasymturnstile}\ \isavar{c}{\isasymrbrakk}\ {\isasymLongrightarrow}\ \isavar{{\isasymGamma}}\ {\isasymturnstile}\ \isavar{c}}%
}%
\SNIP{Hybrids-Paper-Statements:thm:ir-disjE1+1-0}{%
\isakeywordONE{thm}\isamarkupfalse%
\ ir{\isacharunderscore}{\kern0pt}disjE{\isadigit{1}}%
\isanewline%
}%
\SNIP{Hybrids-Paper-Statements:thm:ir-disjE1+1-1}{%
\isa{{\isasymlbrakk}\isavar{{\isasymGamma}}\ {\isasymturnstile}\ \isavar{a}\ \isactrlbold {\isasymor}\ \isavar{b}{\isacharsemicolon}{\kern0pt}\ \isavar{a}\ {\isasymtriangleright}\ \isavar{{\isasymGamma}}\ {\isasymturnstile}\ \isavar{c}{\isacharsemicolon}{\kern0pt}\ \isavar{b}\ {\isasymtriangleright}\ \isavar{{\isasymGamma}}\ {\isasymturnstile}\ \isavar{c}{\isasymrbrakk}\ {\isasymLongrightarrow}\ \isavar{{\isasymGamma}}\ {\isasymturnstile}\ \isavar{c}}%
}%
\SNIP{Hybrids-Paper-Statements:thm:ir-disjE2+1-0}{%
\isakeywordONE{thm}\isamarkupfalse%
\ ir{\isacharunderscore}{\kern0pt}disjE{\isadigit{2}}%
\isanewline%
}%
\SNIP{Hybrids-Paper-Statements:thm:ir-disjE2+1-1}{%
\isa{\isavar{{\isasymGamma}}\ {\isasymturnstile}\ \isactrlbold {\isasymnot}{\isacharparenleft}{\kern0pt}\isavar{a}\ \isactrlbold {\isasymor}\ \isavar{b}{\isacharparenright}{\kern0pt}\ {\isasymLongrightarrow}\ \isavar{{\isasymGamma}}\ {\isasymturnstile}\ \isactrlbold {\isasymnot}\isavar{a}}%
}%
\SNIP{Hybrids-Paper-Statements:thm:ir-disjE3+1-0}{%
\isakeywordONE{thm}\isamarkupfalse%
\ ir{\isacharunderscore}{\kern0pt}disjE{\isadigit{3}}%
\isanewline%
}%
\SNIP{Hybrids-Paper-Statements:thm:ir-disjE3+1-1}{%
\isa{\isavar{{\isasymGamma}}\ {\isasymturnstile}\ \isactrlbold {\isasymnot}{\isacharparenleft}{\kern0pt}\isavar{a}\ \isactrlbold {\isasymor}\ \isavar{b}{\isacharparenright}{\kern0pt}\ {\isasymLongrightarrow}\ \isavar{{\isasymGamma}}\ {\isasymturnstile}\ \isactrlbold {\isasymnot}\isavar{b}}%
}%
\SNIP{Hybrids-Paper-Statements:thm:ir-disjI1+1-0}{%
\isakeywordONE{thm}\isamarkupfalse%
\ ir{\isacharunderscore}{\kern0pt}disjI{\isadigit{1}}%
\isanewline%
}%
\SNIP{Hybrids-Paper-Statements:thm:ir-disjI1+1-1}{%
\isa{{\isasymlbrakk}\isavar{{\isasymGamma}}\ {\isasymturnstile}\ \isavar{a}{\isacharsemicolon}{\kern0pt}\ \isaconst{wft}\ \isavar{b}{\isasymrbrakk}\ {\isasymLongrightarrow}\ \isavar{{\isasymGamma}}\ {\isasymturnstile}\ \isavar{a}\ \isactrlbold {\isasymor}\ \isavar{b}}%
}%
\SNIP{Hybrids-Paper-Statements:thm:ir-disjI2+1-0}{%
\isakeywordONE{thm}\isamarkupfalse%
\ ir{\isacharunderscore}{\kern0pt}disjI{\isadigit{2}}%
\isanewline%
}%
\SNIP{Hybrids-Paper-Statements:thm:ir-disjI2+1-1}{%
\isa{{\isasymlbrakk}\isavar{{\isasymGamma}}\ {\isasymturnstile}\ \isavar{b}{\isacharsemicolon}{\kern0pt}\ \isaconst{wft}\ \isavar{a}{\isasymrbrakk}\ {\isasymLongrightarrow}\ \isavar{{\isasymGamma}}\ {\isasymturnstile}\ \isavar{a}\ \isactrlbold {\isasymor}\ \isavar{b}}%
}%
\SNIP{Hybrids-Paper-Statements:thm:ir-disjI3+1-0}{%
\isakeywordONE{thm}\isamarkupfalse%
\ ir{\isacharunderscore}{\kern0pt}disjI{\isadigit{3}}%
\isanewline%
}%
\SNIP{Hybrids-Paper-Statements:thm:ir-disjI3+1-1}{%
\isa{{\isasymlbrakk}\isavar{{\isasymGamma}}\ {\isasymturnstile}\ \isactrlbold {\isasymnot}\isavar{a}{\isacharsemicolon}{\kern0pt}\ \isavar{{\isasymGamma}}\ {\isasymturnstile}\ \isactrlbold {\isasymnot}\isavar{b}{\isasymrbrakk}\ {\isasymLongrightarrow}\ \isavar{{\isasymGamma}}\ {\isasymturnstile}\ \isactrlbold {\isasymnot}{\isacharparenleft}{\kern0pt}\isavar{a}\ \isactrlbold {\isasymor}\ \isavar{b}{\isacharparenright}{\kern0pt}}%
}%
\SNIP{Hybrids-Paper-Statements:thm:ir-dnegE+1-0}{%
\isakeywordONE{thm}\isamarkupfalse%
\ ir{\isacharunderscore}{\kern0pt}dnegE%
\isanewline%
}%
\SNIP{Hybrids-Paper-Statements:thm:ir-dnegE+1-1}{%
\isa{\isavar{{\isasymGamma}}\ {\isasymturnstile}\ \isactrlbold {\isasymnot}\isactrlbold {\isasymnot}\isavar{a}\ {\isasymLongrightarrow}\ \isavar{{\isasymGamma}}\ {\isasymturnstile}\ \isavar{a}}%
}%
\SNIP{Hybrids-Paper-Statements:thm:ir-dnegI+1-0}{%
\isakeywordONE{thm}\isamarkupfalse%
\ ir{\isacharunderscore}{\kern0pt}dnegI%
\isanewline%
}%
\SNIP{Hybrids-Paper-Statements:thm:ir-dnegI+1-1}{%
\isa{\isavar{{\isasymGamma}}\ {\isasymturnstile}\ \isavar{a}\ {\isasymLongrightarrow}\ \isavar{{\isasymGamma}}\ {\isasymturnstile}\ \isactrlbold {\isasymnot}\isactrlbold {\isasymnot}\isavar{a}}%
}%
\SNIP{Hybrids-Paper-Statements:thm:ir-eqTI+1-0}{%
\isakeywordONE{thm}\isamarkupfalse%
\ ir{\isacharunderscore}{\kern0pt}eqTI%
\isanewline%
}%
\SNIP{Hybrids-Paper-Statements:thm:ir-eqTI+1-1}{%
\isa{{\isasymlbrakk}\isavar{{\isasymGamma}}\ {\isasymturnstile}\ \isavar{a}\ \isactrlbold N{\isacharsemicolon}{\kern0pt}\ \isavar{{\isasymGamma}}\ {\isasymturnstile}\ \isavar{b}\ \isactrlbold N{\isasymrbrakk}\ {\isasymLongrightarrow}\ \isavar{{\isasymGamma}}\ {\isasymturnstile}\ \isavar{a}\ \isactrlbold {\isacharequal}{\kern0pt}\ \isavar{b}\ \isactrlbold B}%
}%
\SNIP{Hybrids-Paper-Statements:thm:ir-hyp+1-0}{%
\isakeywordONE{thm}\isamarkupfalse%
\ ir{\isacharunderscore}{\kern0pt}hyp%
\isanewline%
}%
\SNIP{Hybrids-Paper-Statements:thm:ir-hyp+1-1}{%
\isa{\isaconst{wft}\ \isavar{c}\ {\isasymLongrightarrow}\ \isavar{c}\ {\isasymtriangleright}\ \isavar{{\isasymGamma}}\ {\isasymturnstile}\ \isavar{c}}%
}%
\SNIP{Hybrids-Paper-Statements:thm:ir-impI-bool+1-0}{%
\isakeywordONE{thm}\isamarkupfalse%
\ ir{\isacharunderscore}{\kern0pt}impI{\isacharunderscore}{\kern0pt}bool%
\isanewline%
}%
\SNIP{Hybrids-Paper-Statements:thm:ir-impI-bool+1-1}{%
\isa{{\isasymlbrakk}\isavar{{\isasymGamma}}\ {\isasymturnstile}\ \isavar{a}\ \isactrlbold B{\isacharsemicolon}{\kern0pt}\ \isavar{a}\ {\isasymtriangleright}\ \isavar{{\isasymGamma}}\ {\isasymturnstile}\ \isavar{c}{\isasymrbrakk}\ {\isasymLongrightarrow}\ \isavar{{\isasymGamma}}\ {\isasymturnstile}\ \isavar{a}\ \isactrlbold {\isasymlongrightarrow}\ \isavar{c}}%
}%
\SNIP{Hybrids-Paper-Statements:thm:ir-impTI+1-0}{%
\isakeywordONE{thm}\isamarkupfalse%
\ ir{\isacharunderscore}{\kern0pt}impTI%
\isanewline%
}%
\SNIP{Hybrids-Paper-Statements:thm:ir-impTI+1-1}{%
\isa{{\isasymlbrakk}\isavar{{\isasymGamma}}\ {\isasymturnstile}\ \isavar{a}\ \isactrlbold B{\isacharsemicolon}{\kern0pt}\ \isavar{{\isasymGamma}}\ {\isasymturnstile}\ \isavar{b}\ \isactrlbold B{\isasymrbrakk}\ {\isasymLongrightarrow}\ \isavar{{\isasymGamma}}\ {\isasymturnstile}\ \isavar{a}\ \isactrlbold {\isasymlongrightarrow}\ \isavar{b}\ \isactrlbold B}%
}%
\SNIP{Hybrids-Paper-Statements:thm:ir-mp+1-0}{%
\isakeywordONE{thm}\isamarkupfalse%
\ ir{\isacharunderscore}{\kern0pt}mp%
\isanewline%
}%
\SNIP{Hybrids-Paper-Statements:thm:ir-mp+1-1}{%
\isa{{\isasymlbrakk}\isavar{{\isasymGamma}}\ {\isasymturnstile}\ \isavar{a}\ \isactrlbold {\isasymlongrightarrow}\ \isavar{b}{\isacharsemicolon}{\kern0pt}\ \isavar{{\isasymGamma}}\ {\isasymturnstile}\ \isavar{a}{\isasymrbrakk}\ {\isasymLongrightarrow}\ \isavar{{\isasymGamma}}\ {\isasymturnstile}\ \isavar{b}}%
}%
\SNIP{Hybrids-Paper-Statements:thm:ir-negE+1-0}{%
\isakeywordONE{thm}\isamarkupfalse%
\ ir{\isacharunderscore}{\kern0pt}negE%
\isanewline%
}%
\SNIP{Hybrids-Paper-Statements:thm:ir-negE+1-1}{%
\isa{{\isasymlbrakk}\isavar{{\isasymGamma}}\ {\isasymturnstile}\ \isactrlbold {\isasymnot}\isavar{a}{\isacharsemicolon}{\kern0pt}\ \isavar{{\isasymGamma}}\ {\isasymturnstile}\ \isavar{a}{\isacharsemicolon}{\kern0pt}\ \isaconst{wft}\ \isavar{c}{\isasymrbrakk}\ {\isasymLongrightarrow}\ \isavar{{\isasymGamma}}\ {\isasymturnstile}\ \isavar{c}}%
}%
\SNIP{Hybrids-Paper-Statements:thm:ir-negTI+1-0}{%
\isakeywordONE{thm}\isamarkupfalse%
\ ir{\isacharunderscore}{\kern0pt}negTI%
\isanewline%
}%
\SNIP{Hybrids-Paper-Statements:thm:ir-negTI+1-1}{%
\isa{\isavar{{\isasymGamma}}\ {\isasymturnstile}\ \isavar{a}\ \isactrlbold B\ {\isasymLongrightarrow}\ \isavar{{\isasymGamma}}\ {\isasymturnstile}\ \isactrlbold {\isasymnot}\isavar{a}\ \isactrlbold B}%
}%
\SNIP{Hybrids-Paper-Statements:thm:ir-not-allE+1-0}{%
\isakeywordONE{thm}\isamarkupfalse%
\ ir{\isacharunderscore}{\kern0pt}not{\isacharunderscore}{\kern0pt}allE%
\isanewline%
}%
\SNIP{Hybrids-Paper-Statements:thm:ir-not-allE+1-1}{%
\isa{{\isasymlbrakk}\isavar{{\isasymGamma}}\ {\isasymturnstile}\ \isactrlbold {\isasymnot}\isactrlbold A\ \isactrlbold {\isasymcdot}\ \isavar{f}{\isacharsemicolon}{\kern0pt}\ \isactrlbold v\isactrlsub {\isadigit{0}}\ \isactrlbold N\ {\isasymtriangleright}\ \isactrlbold {\isasymnot}{\isacharparenleft}{\kern0pt}{\isasymupharpoonleft}\isavar{f}{\isacharparenright}{\kern0pt}\ \isactrlbold {\isasymcdot}\ \isactrlbold v\isactrlsub {\isadigit{0}}\ {\isasymtriangleright}\ {\isasymupharpoonleft}\isavar{{\isasymGamma}}\ {\isasymturnstile}\ {\isasymupharpoonleft}\isavar{c}{\isasymrbrakk}\ {\isasymLongrightarrow}\ \isavar{{\isasymGamma}}\ {\isasymturnstile}\ \isavar{c}}%
}%
\SNIP{Hybrids-Paper-Statements:thm:ir-not-allI+1-0}{%
\isakeywordONE{thm}\isamarkupfalse%
\ ir{\isacharunderscore}{\kern0pt}not{\isacharunderscore}{\kern0pt}allI%
\isanewline%
}%
\SNIP{Hybrids-Paper-Statements:thm:ir-not-allI+1-1}{%
\isa{{\isasymlbrakk}\isavar{{\isasymGamma}}\ {\isasymturnstile}\ \isactrlbold {\isasymnot}\isavar{f}\ \isactrlbold {\isasymcdot}\ \isavar{a}{\isacharsemicolon}{\kern0pt}\ \isavar{{\isasymGamma}}\ {\isasymturnstile}\ \isavar{a}\ \isactrlbold N{\isasymrbrakk}\ {\isasymLongrightarrow}\ \isavar{{\isasymGamma}}\ {\isasymturnstile}\ \isactrlbold {\isasymnot}\isactrlbold A\ \isactrlbold {\isasymcdot}\ \isavar{f}}%
}%
\SNIP{Hybrids-Paper-Statements:thm:ir-orTI+1-0}{%
\isakeywordONE{thm}\isamarkupfalse%
\ ir{\isacharunderscore}{\kern0pt}orTI%
\isanewline%
}%
\SNIP{Hybrids-Paper-Statements:thm:ir-orTI+1-1}{%
\isa{{\isasymlbrakk}\isavar{{\isasymGamma}}\ {\isasymturnstile}\ \isavar{a}\ \isactrlbold B{\isacharsemicolon}{\kern0pt}\ \isavar{{\isasymGamma}}\ {\isasymturnstile}\ \isavar{b}\ \isactrlbold B{\isasymrbrakk}\ {\isasymLongrightarrow}\ \isavar{{\isasymGamma}}\ {\isasymturnstile}\ \isavar{a}\ \isactrlbold {\isasymor}\ \isavar{b}\ \isactrlbold B}%
}%
\SNIP{Hybrids-Paper-Statements:thm:ir-sub1+1-0}{%
\isakeywordONE{thm}\isamarkupfalse%
\ ir{\isacharunderscore}{\kern0pt}sub{\isadigit{1}}%
\isanewline%
}%
\SNIP{Hybrids-Paper-Statements:thm:ir-sub1+1-1}{%
\isa{{\isasymlbrakk}\isavar{{\isasymGamma}}\ {\isasymturnstile}\ \isavar{c}{\isacharsemicolon}{\kern0pt}\ \isaconst{wfc}\ \isavar{{\isasymGamma}}{\isacharsemicolon}{\kern0pt}\ \isaconst{wft}\ \isavar{s}{\isasymrbrakk}\ {\isasymLongrightarrow}\ {\isacharbrackleft}{\kern0pt}\isavar{v}{\isasymZpinj}\isavar{s}{\isacharbrackright}{\kern0pt}\isavar{{\isasymGamma}}\ {\isasymturnstile}\ {\isacharbrackleft}{\kern0pt}\isavar{v}{\isasymZpinj}\isavar{s}{\isacharbrackright}{\kern0pt}\isavar{c}}%
}%
\SNIP{Hybrids-Paper-Statements:thm:ir-subf+1-0}{%
\isakeywordONE{thm}\isamarkupfalse%
\ ir{\isacharunderscore}{\kern0pt}subf%
\isanewline%
}%
\SNIP{Hybrids-Paper-Statements:thm:ir-subf+1-1}{%
\isa{{\isasymlbrakk}\isavar{{\isasymGamma}}\ {\isasymturnstile}\ \isavar{c}{\isacharsemicolon}{\kern0pt}\ \isaconst{wfc}\ \isavar{{\isasymGamma}}{\isacharsemicolon}{\kern0pt}\ {\isasymAnd}\isabound{v}{\isachardot}{\kern0pt}\ \isaconst{wft}\ {\isacharparenleft}{\kern0pt}\isavar{{\isasymsigma}}\ \isabound{v}{\isacharparenright}{\kern0pt}{\isasymrbrakk}\ {\isasymLongrightarrow}\ {\isacharparenleft}{\kern0pt}{\isasymdownharpoonleft}{\isacharparenright}{\kern0pt}\ \isavar{{\isasymsigma}}\ {\isacharbar}{\kern0pt}{\isacharbackquote}{\kern0pt}{\isacharbar}{\kern0pt}\ \isavar{{\isasymGamma}}\ {\isasymturnstile}\ \isavar{{\isasymsigma}}\ {\isasymdownharpoonleft}\ \isavar{c}}%
}%
\SNIP{Hybrids-Paper-Statements:thm:ir-suc-ne0+1-0}{%
\isakeywordONE{thm}\isamarkupfalse%
\ ir{\isacharunderscore}{\kern0pt}suc{\isacharunderscore}{\kern0pt}ne{\isadigit{0}}%
\isanewline%
}%
\SNIP{Hybrids-Paper-Statements:thm:ir-suc-ne0+1-1}{%
\isa{\isavar{{\isasymGamma}}\ {\isasymturnstile}\ \isavar{a}\ \isactrlbold N\ {\isasymLongrightarrow}\ \isavar{{\isasymGamma}}\ {\isasymturnstile}\ \isactrlbold S\ \isavar{a}\ \isactrlbold {\isasymnoteq}\ \isactrlbold {\isadigit{0}}}%
}%
\SNIP{Hybrids-Paper-Statements:thm:ir-weaken-sub+1-0}{%
\isakeywordONE{thm}\isamarkupfalse%
\ ir{\isacharunderscore}{\kern0pt}weaken{\isacharunderscore}{\kern0pt}sub%
\isanewline%
}%
\SNIP{Hybrids-Paper-Statements:thm:ir-weaken-sub+1-1}{%
\isa{{\isasymlbrakk}\isavar{{\isasymGamma}}\ {\isasymturnstile}\ \isavar{c}{\isacharsemicolon}{\kern0pt}\ \isavar{{\isasymGamma}}\ {\isacharbar}{\kern0pt}{\isasymsubseteq}{\isacharbar}{\kern0pt}\ \isavar{{\isasymDelta}}{\isasymrbrakk}\ {\isasymLongrightarrow}\ \isavar{{\isasymDelta}}\ {\isasymturnstile}\ \isavar{c}}%
}%
\SNIP{Hybrids-Paper-Statements:thm:n2pr-derives+1-0}{%
\isakeywordONE{thm}\isamarkupfalse%
\ n{\isadigit{2}}pr{\isacharunderscore}{\kern0pt}derives%
\isanewline%
}%
\SNIP{Hybrids-Paper-Statements:thm:n2pr-derives+1-1}{%
\isa{\isaconst{n{\isadigit{2}}pr}\ {\isacharparenleft}{\kern0pt}{\isasymlambda}\isabound{x}\ \isabound{y}{\isachardot}{\kern0pt}\ {\isasymlbrace}\isaconst{try{\isacharunderscore}{\kern0pt}rule}\ \isaconst{derives}\ \isabound{x}\ \isabound{y}{\isasymrbrace}{\isacharparenright}{\kern0pt}}%
}%
\SNIP{Hybrids-Paper-Statements:context:sri-tab-0}{%
\isakeywordONE{context}\isamarkupfalse%
\ sri{\isacharunderscore}{\kern0pt}tab%
}%
\SNIP{Hybrids-Paper-Statements:thm:rkhf-rkof-0}{%
\isakeywordONE{thm}\isamarkupfalse%
\ rkhf{\isacharunderscore}{\kern0pt}rkof{\isachardot}{\kern0pt}intros%
\isanewline%
}%
\SNIP{Hybrids-Paper-Statements:thm:rkhf-rkof-1}{%
\isa{\isaconst{rkhf}\ \isavar{Pr}\ {\isacharparenleft}{\kern0pt}\isaconst{Suc}\ \isavar{s}{\isacharparenright}{\kern0pt}\ {\isacharparenleft}{\kern0pt}\isactrlbold {\isasymlambda}\isavar{b}{\isacharparenright}{\kern0pt}\ {\isacharparenleft}{\kern0pt}\isaconst{rkhR}\ {\isacharparenleft}{\kern0pt}\isaconst{rhLam}\ \isavar{b}{\isacharparenright}{\kern0pt}{\isacharparenright}{\kern0pt}\isasep\isanewline%
}%
\SNIP{Hybrids-Paper-Statements:thm:rkhf-rkof-2}{%
\isaconst{rkhf}\ \isavar{Pr}\ {\isacharparenleft}{\kern0pt}\isaconst{Suc}\ \isavar{s}{\isacharparenright}{\kern0pt}\ \isactrlbold R\ {\isacharparenleft}{\kern0pt}\isaconst{rkhR}\ \isaconst{rhR{\isadigit{0}}}{\isacharparenright}{\kern0pt}\isasep\isanewline%
}%
\SNIP{Hybrids-Paper-Statements:thm:rkhf-rkof-3}{%
\isaconst{rkhf}\ \isavar{Pr}\ {\isacharparenleft}{\kern0pt}\isaconst{Suc}\ \isavar{s}{\isacharparenright}{\kern0pt}\ \isactrlbold A\ {\isacharparenleft}{\kern0pt}\isaconst{rkhR}\ \isaconst{rhA}{\isacharparenright}{\kern0pt}\isasep\isanewline%
}%
\SNIP{Hybrids-Paper-Statements:thm:rkhf-rkof-4}{%
\isaconst{rkhf}\ \isavar{Pr}\ \isavar{s}\ \isavar{t}\ {\isacharparenleft}{\kern0pt}\isaconst{rkhR}\ \isaconst{rhR{\isadigit{0}}}{\isacharparenright}{\kern0pt}\ {\isasymLongrightarrow}\ \isaconst{rkhf}\ \isavar{Pr}\ {\isacharparenleft}{\kern0pt}\isaconst{Suc}\ \isavar{s}{\isacharparenright}{\kern0pt}\ {\isacharparenleft}{\kern0pt}\isavar{t}\ \isactrlbold {\isasymcdot}\ \isavar{g}{\isacharparenright}{\kern0pt}\ {\isacharparenleft}{\kern0pt}\isaconst{rkhR}\ {\isacharparenleft}{\kern0pt}\isaconst{rhR{\isadigit{1}}}\ \isavar{g}{\isacharparenright}{\kern0pt}{\isacharparenright}{\kern0pt}\isasep\isanewline%
}%
\SNIP{Hybrids-Paper-Statements:thm:rkhf-rkof-5}{%
\isaconst{rkhf}\ \isavar{Pr}\ \isavar{s}\ \isavar{t}\ {\isacharparenleft}{\kern0pt}\isaconst{rkhR}\ {\isacharparenleft}{\kern0pt}\isaconst{rhR{\isadigit{1}}}\ \isavar{g}{\isacharparenright}{\kern0pt}{\isacharparenright}{\kern0pt}\ {\isasymLongrightarrow}\ \isaconst{rkhf}\ \isavar{Pr}\ {\isacharparenleft}{\kern0pt}\isaconst{Suc}\ \isavar{s}{\isacharparenright}{\kern0pt}\ {\isacharparenleft}{\kern0pt}\isavar{t}\ \isactrlbold {\isasymcdot}\ \isavar{h}{\isacharparenright}{\kern0pt}\ {\isacharparenleft}{\kern0pt}\isaconst{rkhR}\ {\isacharparenleft}{\kern0pt}\isaconst{rhR{\isadigit{2}}}\ \isavar{g}\ \isavar{h}{\isacharparenright}{\kern0pt}{\isacharparenright}{\kern0pt}\isasep\isanewline%
}%
\SNIP{Hybrids-Paper-Statements:thm:rkhf-rkof-6}{%
{\isasymlbrakk}\isaconst{rkhf}\ \isavar{Pr}\ \isavar{s}\ \isavar{t}\ {\isacharparenleft}{\kern0pt}\isaconst{rkhR}\ {\isacharparenleft}{\kern0pt}\isaconst{rhLam}\ \isavar{b}{\isacharparenright}{\kern0pt}{\isacharparenright}{\kern0pt}{\isacharsemicolon}{\kern0pt}\ \isaconst{rkhf}\ \isavar{Pr}\ \isavar{s}\ {\isacharparenleft}{\kern0pt}\isaconst{bsub}\ \isavar{u}\ \isavar{b}{\isacharparenright}{\kern0pt}\ \isavar{w}{\isasymrbrakk}\ {\isasymLongrightarrow}\ \isaconst{rkhf}\ \isavar{Pr}\ {\isacharparenleft}{\kern0pt}\isaconst{Suc}\ \isavar{s}{\isacharparenright}{\kern0pt}\ {\isacharparenleft}{\kern0pt}\isavar{t}\ \isactrlbold {\isasymcdot}\ \isavar{u}{\isacharparenright}{\kern0pt}\ \isavar{w}\isasep\isanewline%
}%
\SNIP{Hybrids-Paper-Statements:thm:rkhf-rkof-7}{%
{\isasymlbrakk}\isaconst{rkhf}\ \isavar{Pr}\ \isavar{s}\ \isavar{t}\ {\isacharparenleft}{\kern0pt}\isaconst{rkhR}\ {\isacharparenleft}{\kern0pt}\isaconst{rhR{\isadigit{2}}}\ \isavar{g}\ \isavar{h}{\isacharparenright}{\kern0pt}{\isacharparenright}{\kern0pt}{\isacharsemicolon}{\kern0pt}\ \isaconst{rkof}\ \isavar{Pr}\ \isavar{s}\ \isavar{m}\ {\isadigit{0}}{\isacharsemicolon}{\kern0pt}\ \isaconst{rkhf}\ \isavar{Pr}\ \isavar{s}\ \isavar{g}\ \isavar{w}{\isasymrbrakk}\ {\isasymLongrightarrow}\ \isaconst{rkhf}\ \isavar{Pr}\ {\isacharparenleft}{\kern0pt}\isaconst{Suc}\ \isavar{s}{\isacharparenright}{\kern0pt}\ {\isacharparenleft}{\kern0pt}\isavar{t}\ \isactrlbold {\isasymcdot}\ \isavar{m}{\isacharparenright}{\kern0pt}\ \isavar{w}\isasep\isanewline%
}%
\SNIP{Hybrids-Paper-Statements:thm:rkhf-rkof-8}{%
{\isasymlbrakk}\isaconst{rkhf}\ \isavar{Pr}\ \isavar{s}\ \isavar{t}\ {\isacharparenleft}{\kern0pt}\isaconst{rkhR}\ {\isacharparenleft}{\kern0pt}\isaconst{rhR{\isadigit{2}}}\ \isavar{g}\ \isavar{h}{\isacharparenright}{\kern0pt}{\isacharparenright}{\kern0pt}{\isacharsemicolon}{\kern0pt}\ \isaconst{rkof}\ \isavar{Pr}\ \isavar{s}\ \isavar{m}\ {\isacharparenleft}{\kern0pt}\isaconst{Suc}\ \isavar{k}{\isacharparenright}{\kern0pt}{\isacharsemicolon}{\kern0pt}\ \isaconst{rkhf}\ \isavar{Pr}\ \isavar{s}\ {\isacharparenleft}{\kern0pt}\isavar{h}\ \isactrlbold {\isasymcdot}\ {\isacharparenleft}{\kern0pt}\isactrlbold n\isavar{k}{\isacharparenright}{\kern0pt}\ \isactrlbold {\isasymcdot}\ {\isacharparenleft}{\kern0pt}\isactrlbold R\ \isactrlbold {\isasymcdot}\ \isavar{g}\ \isactrlbold {\isasymcdot}\ \isavar{h}\ \isactrlbold {\isasymcdot}\ {\isacharparenleft}{\kern0pt}\isactrlbold n\isavar{k}{\isacharparenright}{\kern0pt}{\isacharparenright}{\kern0pt}{\isacharparenright}{\kern0pt}\ \isavar{w}{\isasymrbrakk}\ {\isasymLongrightarrow}\ \isaconst{rkhf}\ \isavar{Pr}\ {\isacharparenleft}{\kern0pt}\isaconst{Suc}\ \isavar{s}{\isacharparenright}{\kern0pt}\ {\isacharparenleft}{\kern0pt}\isavar{t}\ \isactrlbold {\isasymcdot}\ \isavar{m}{\isacharparenright}{\kern0pt}\ \isavar{w}\isasep\isanewline%
}%
\SNIP{Hybrids-Paper-Statements:thm:rkhf-rkof-9}{%
\isavar{k}\ {\isasymin}\ \isafree{E}\ {\isasymLongrightarrow}\ \isaconst{rkhf}\ \isavar{Pr}\ {\isacharparenleft}{\kern0pt}\isaconst{Suc}\ \isavar{s}{\isacharparenright}{\kern0pt}\ {\isacharparenleft}{\kern0pt}\isaconst{sri{\isacharunderscore}{\kern0pt}c}\ \isavar{k}{\isacharparenright}{\kern0pt}\ {\isacharparenleft}{\kern0pt}\isaconst{rkhI}\ \isavar{k}\ {\isacharbrackleft}{\kern0pt}{\isacharbrackright}{\kern0pt}{\isacharparenright}{\kern0pt}\isasep\isanewline%
}%
\SNIP{Hybrids-Paper-Statements:thm:rkhf-rkof-10}{%
{\isasymlbrakk}\isaconst{rkhf}\ \isavar{Pr}\ \isavar{s}\ \isavar{t}\ {\isacharparenleft}{\kern0pt}\isaconst{rkhI}\ \isavar{k}\ \isavar{ts}{\isacharparenright}{\kern0pt}{\isacharsemicolon}{\kern0pt}\ \isaconst{length}\ \isavar{ts}\ {\isacharless}{\kern0pt}\ \isafree{ar}\ \isavar{k}{\isasymrbrakk}\ {\isasymLongrightarrow}\ \isaconst{rkhf}\ \isavar{Pr}\ {\isacharparenleft}{\kern0pt}\isaconst{Suc}\ \isavar{s}{\isacharparenright}{\kern0pt}\ {\isacharparenleft}{\kern0pt}\isavar{t}\ \isactrlbold {\isasymcdot}\ \isavar{u}{\isacharparenright}{\kern0pt}\ {\isacharparenleft}{\kern0pt}\isaconst{rkhI}\ \isavar{k}\ {\isacharparenleft}{\kern0pt}\isavar{ts}\ {\isacharat}{\kern0pt}\ {\isacharbrackleft}{\kern0pt}\isavar{u}{\isacharbrackright}{\kern0pt}{\isacharparenright}{\kern0pt}{\isacharparenright}{\kern0pt}\isasep\isanewline%
}%
\SNIP{Hybrids-Paper-Statements:thm:rkhf-rkof-11}{%
\isaconst{rkof}\ \isavar{Pr}\ {\isacharparenleft}{\kern0pt}\isaconst{Suc}\ \isavar{s}{\isacharparenright}{\kern0pt}\ \isactrlbold {\isadigit{0}}\ {\isadigit{0}}\isasep\isanewline%
}%
\SNIP{Hybrids-Paper-Statements:thm:rkhf-rkof-12}{%
\isaconst{rkof}\ \isavar{Pr}\ \isavar{s}\ \isavar{a}\ \isavar{ra}\ {\isasymLongrightarrow}\ \isaconst{rkof}\ \isavar{Pr}\ {\isacharparenleft}{\kern0pt}\isaconst{Suc}\ \isavar{s}{\isacharparenright}{\kern0pt}\ {\isacharparenleft}{\kern0pt}\isactrlbold S\ \isavar{a}{\isacharparenright}{\kern0pt}\ {\isacharparenleft}{\kern0pt}\isaconst{Suc}\ \isavar{ra}{\isacharparenright}{\kern0pt}\isasep\isanewline%
}%
\SNIP{Hybrids-Paper-Statements:thm:rkhf-rkof-13}{%
{\isasymlbrakk}\isaconst{rkof}\ \isavar{Pr}\ \isavar{s}\ \isavar{a}\ \isavar{na}{\isacharsemicolon}{\kern0pt}\ \isaconst{rkof}\ \isavar{Pr}\ \isavar{s}\ \isavar{b}\ \isavar{nb}{\isasymrbrakk}\ {\isasymLongrightarrow}\ \isaconst{rkof}\ \isavar{Pr}\ {\isacharparenleft}{\kern0pt}\isaconst{Suc}\ \isavar{s}{\isacharparenright}{\kern0pt}\ {\isacharparenleft}{\kern0pt}\isavar{a}\ \isactrlbold {\isacharequal}{\kern0pt}\ \isavar{b}{\isacharparenright}{\kern0pt}\ {\isasymlbrace}\isavar{na}\ {\isacharequal}{\kern0pt}\ \isavar{nb}{\isasymrbrace}\isasep\isanewline%
}%
\SNIP{Hybrids-Paper-Statements:thm:rkhf-rkof-14}{%
\isaconst{rkof}\ \isavar{Pr}\ \isavar{s}\ \isavar{a}\ {\isasymlbrace}\isaconst{False}{\isasymrbrace}\ {\isasymLongrightarrow}\ \isaconst{rkof}\ \isavar{Pr}\ {\isacharparenleft}{\kern0pt}\isaconst{Suc}\ \isavar{s}{\isacharparenright}{\kern0pt}\ {\isacharparenleft}{\kern0pt}\isactrlbold {\isasymnot}\isavar{a}{\isacharparenright}{\kern0pt}\ {\isasymlbrace}\isaconst{True}{\isasymrbrace}\isasep\isanewline%
}%
\SNIP{Hybrids-Paper-Statements:thm:rkhf-rkof-15}{%
\isaconst{rkof}\ \isavar{Pr}\ \isavar{s}\ \isavar{a}\ {\isasymlbrace}\isaconst{True}{\isasymrbrace}\ {\isasymLongrightarrow}\ \isaconst{rkof}\ \isavar{Pr}\ {\isacharparenleft}{\kern0pt}\isaconst{Suc}\ \isavar{s}{\isacharparenright}{\kern0pt}\ {\isacharparenleft}{\kern0pt}\isactrlbold {\isasymnot}\isavar{a}{\isacharparenright}{\kern0pt}\ {\isasymlbrace}\isaconst{False}{\isasymrbrace}\isasep\isanewline%
}%
\SNIP{Hybrids-Paper-Statements:thm:rkhf-rkof-16}{%
\isaconst{rkof}\ \isavar{Pr}\ \isavar{s}\ \isavar{a}\ {\isasymlbrace}\isaconst{True}{\isasymrbrace}\ {\isasymLongrightarrow}\ \isaconst{rkof}\ \isavar{Pr}\ {\isacharparenleft}{\kern0pt}\isaconst{Suc}\ \isavar{s}{\isacharparenright}{\kern0pt}\ {\isacharparenleft}{\kern0pt}\isavar{a}\ \isactrlbold {\isasymor}\ \isavar{b}{\isacharparenright}{\kern0pt}\ {\isasymlbrace}\isaconst{True}{\isasymrbrace}\isasep\isanewline%
}%
\SNIP{Hybrids-Paper-Statements:thm:rkhf-rkof-17}{%
\isaconst{rkof}\ \isavar{Pr}\ \isavar{s}\ \isavar{b}\ {\isasymlbrace}\isaconst{True}{\isasymrbrace}\ {\isasymLongrightarrow}\ \isaconst{rkof}\ \isavar{Pr}\ {\isacharparenleft}{\kern0pt}\isaconst{Suc}\ \isavar{s}{\isacharparenright}{\kern0pt}\ {\isacharparenleft}{\kern0pt}\isavar{a}\ \isactrlbold {\isasymor}\ \isavar{b}{\isacharparenright}{\kern0pt}\ {\isasymlbrace}\isaconst{True}{\isasymrbrace}\isasep\isanewline%
}%
\SNIP{Hybrids-Paper-Statements:thm:rkhf-rkof-18}{%
{\isasymlbrakk}\isaconst{rkof}\ \isavar{Pr}\ \isavar{s}\ \isavar{a}\ {\isasymlbrace}\isaconst{False}{\isasymrbrace}{\isacharsemicolon}{\kern0pt}\ \isaconst{rkof}\ \isavar{Pr}\ \isavar{s}\ \isavar{b}\ {\isasymlbrace}\isaconst{False}{\isasymrbrace}{\isasymrbrakk}\ {\isasymLongrightarrow}\ \isaconst{rkof}\ \isavar{Pr}\ {\isacharparenleft}{\kern0pt}\isaconst{Suc}\ \isavar{s}{\isacharparenright}{\kern0pt}\ {\isacharparenleft}{\kern0pt}\isavar{a}\ \isactrlbold {\isasymor}\ \isavar{b}{\isacharparenright}{\kern0pt}\ {\isasymlbrace}\isaconst{False}{\isasymrbrace}\isasep\isanewline%
}%
\SNIP{Hybrids-Paper-Statements:thm:rkhf-rkof-19}{%
{\isasymlbrakk}\isaconst{rkhf}\ \isavar{Pr}\ \isavar{s}\ \isavar{t}\ {\isacharparenleft}{\kern0pt}\isaconst{rkhR}\ {\isacharparenleft}{\kern0pt}\isaconst{rhLam}\ \isavar{b}{\isacharparenright}{\kern0pt}{\isacharparenright}{\kern0pt}{\isacharsemicolon}{\kern0pt}\ \isaconst{rkof}\ \isavar{Pr}\ \isavar{s}\ {\isacharparenleft}{\kern0pt}\isaconst{bsub}\ \isavar{u}\ \isavar{b}{\isacharparenright}{\kern0pt}\ \isavar{r}{\isasymrbrakk}\ {\isasymLongrightarrow}\ \isaconst{rkof}\ \isavar{Pr}\ {\isacharparenleft}{\kern0pt}\isaconst{Suc}\ \isavar{s}{\isacharparenright}{\kern0pt}\ {\isacharparenleft}{\kern0pt}\isavar{t}\ \isactrlbold {\isasymcdot}\ \isavar{u}{\isacharparenright}{\kern0pt}\ \isavar{r}\isasep\isanewline%
}%
\SNIP{Hybrids-Paper-Statements:thm:rkhf-rkof-20}{%
{\isasymlbrakk}\isaconst{rkhf}\ \isavar{Pr}\ \isavar{s}\ \isavar{t}\ {\isacharparenleft}{\kern0pt}\isaconst{rkhR}\ {\isacharparenleft}{\kern0pt}\isaconst{rhR{\isadigit{2}}}\ \isavar{g}\ \isavar{h}{\isacharparenright}{\kern0pt}{\isacharparenright}{\kern0pt}{\isacharsemicolon}{\kern0pt}\ \isaconst{rkof}\ \isavar{Pr}\ \isavar{s}\ \isavar{m}\ {\isadigit{0}}{\isacharsemicolon}{\kern0pt}\ \isaconst{rkof}\ \isavar{Pr}\ \isavar{s}\ \isavar{g}\ \isavar{r}{\isasymrbrakk}\ {\isasymLongrightarrow}\ \isaconst{rkof}\ \isavar{Pr}\ {\isacharparenleft}{\kern0pt}\isaconst{Suc}\ \isavar{s}{\isacharparenright}{\kern0pt}\ {\isacharparenleft}{\kern0pt}\isavar{t}\ \isactrlbold {\isasymcdot}\ \isavar{m}{\isacharparenright}{\kern0pt}\ \isavar{r}\isasep\isanewline%
}%
\SNIP{Hybrids-Paper-Statements:thm:rkhf-rkof-21}{%
{\isasymlbrakk}\isaconst{rkhf}\ \isavar{Pr}\ \isavar{s}\ \isavar{t}\ {\isacharparenleft}{\kern0pt}\isaconst{rkhR}\ {\isacharparenleft}{\kern0pt}\isaconst{rhR{\isadigit{2}}}\ \isavar{g}\ \isavar{h}{\isacharparenright}{\kern0pt}{\isacharparenright}{\kern0pt}{\isacharsemicolon}{\kern0pt}\ \isaconst{rkof}\ \isavar{Pr}\ \isavar{s}\ \isavar{m}\ {\isacharparenleft}{\kern0pt}\isaconst{Suc}\ \isavar{k}{\isacharparenright}{\kern0pt}{\isacharsemicolon}{\kern0pt}\ \isaconst{rkof}\ \isavar{Pr}\ \isavar{s}\ {\isacharparenleft}{\kern0pt}\isavar{h}\ \isactrlbold {\isasymcdot}\ {\isacharparenleft}{\kern0pt}\isactrlbold n\isavar{k}{\isacharparenright}{\kern0pt}\ \isactrlbold {\isasymcdot}\ {\isacharparenleft}{\kern0pt}\isactrlbold R\ \isactrlbold {\isasymcdot}\ \isavar{g}\ \isactrlbold {\isasymcdot}\ \isavar{h}\ \isactrlbold {\isasymcdot}\ {\isacharparenleft}{\kern0pt}\isactrlbold n\isavar{k}{\isacharparenright}{\kern0pt}{\isacharparenright}{\kern0pt}{\isacharparenright}{\kern0pt}\ \isavar{r}{\isasymrbrakk}\ {\isasymLongrightarrow}\ \isaconst{rkof}\ \isavar{Pr}\ {\isacharparenleft}{\kern0pt}\isaconst{Suc}\ \isavar{s}{\isacharparenright}{\kern0pt}\ {\isacharparenleft}{\kern0pt}\isavar{t}\ \isactrlbold {\isasymcdot}\ \isavar{m}{\isacharparenright}{\kern0pt}\ \isavar{r}\isasep\isanewline%
}%
\SNIP{Hybrids-Paper-Statements:thm:rkhf-rkof-22}{%
{\isasymlbrakk}\isaconst{rkhf}\ \isavar{Pr}\ \isavar{s}\ \isavar{t}\ {\isacharparenleft}{\kern0pt}\isaconst{rkhR}\ \isaconst{rhA}{\isacharparenright}{\kern0pt}{\isacharsemicolon}{\kern0pt}\ {\isasymlbrace}\isavar{P}{\isasymrbrace}\ {\isasymle}\ \isavar{s}{\isacharsemicolon}{\kern0pt}\ \isavar{Pr}\ \isavar{P}\ {\isacharbraceleft}{\kern0pt}{\isacharbar}{\kern0pt}\isactrlbold v\isactrlsub {\isadigit{0}}\ \isactrlbold N{\isacharbar}{\kern0pt}{\isacharbraceright}{\kern0pt}\ {\isacharparenleft}{\kern0pt}{\isacharparenleft}{\kern0pt}{\isasymupharpoonleft}\isavar{u}{\isacharparenright}{\kern0pt}\ \isactrlbold {\isasymcdot}\ \isactrlbold v\isactrlsub {\isadigit{0}}{\isacharparenright}{\kern0pt}{\isasymrbrakk}\ {\isasymLongrightarrow}\ \isaconst{rkof}\ \isavar{Pr}\ {\isacharparenleft}{\kern0pt}\isaconst{Suc}\ \isavar{s}{\isacharparenright}{\kern0pt}\ {\isacharparenleft}{\kern0pt}\isavar{t}\ \isactrlbold {\isasymcdot}\ \isavar{u}{\isacharparenright}{\kern0pt}\ {\isasymlbrace}\isaconst{True}{\isasymrbrace}\isasep\isanewline%
}%
\SNIP{Hybrids-Paper-Statements:thm:rkhf-rkof-23}{%
{\isasymlbrakk}\isaconst{rkhf}\ \isavar{Pr}\ \isavar{s}\ \isavar{t}\ {\isacharparenleft}{\kern0pt}\isaconst{rkhR}\ \isaconst{rhA}{\isacharparenright}{\kern0pt}{\isacharsemicolon}{\kern0pt}\ {\isasymlbrace}\isavar{P}{\isasymrbrace}\ {\isasymle}\ \isavar{s}{\isacharsemicolon}{\kern0pt}\ \isavar{Pr}\ \isavar{P}\ {\isasymemptyset}\ {\isacharparenleft}{\kern0pt}\isactrlbold {\isasymnot}\isavar{u}\ \isactrlbold {\isasymcdot}\ {\isacharparenleft}{\kern0pt}\isactrlbold n\isavar{i}{\isacharparenright}{\kern0pt}{\isacharparenright}{\kern0pt}{\isasymrbrakk}\ {\isasymLongrightarrow}\ \isaconst{rkof}\ \isavar{Pr}\ {\isacharparenleft}{\kern0pt}\isaconst{Suc}\ \isavar{s}{\isacharparenright}{\kern0pt}\ {\isacharparenleft}{\kern0pt}\isavar{t}\ \isactrlbold {\isasymcdot}\ \isavar{u}{\isacharparenright}{\kern0pt}\ {\isasymlbrace}\isaconst{False}{\isasymrbrace}\isasep\isanewline%
}%
\SNIP{Hybrids-Paper-Statements:thm:rkhf-rkof-24}{%
{\isasymlbrakk}\isaconst{rkhf}\ \isavar{Pr}\ \isavar{s}\ \isavar{t}\ {\isacharparenleft}{\kern0pt}\isaconst{rkhI}\ \isavar{k}\ \isavar{ts}{\isacharparenright}{\kern0pt}{\isacharsemicolon}{\kern0pt}\ \isaconst{length}\ \isavar{ts}\ {\isacharequal}{\kern0pt}\ \isafree{ar}\ \isavar{k}{\isacharsemicolon}{\kern0pt}\ \isaconst{length}\ \isavar{ns}\ {\isacharequal}{\kern0pt}\ \isafree{ar}\ \isavar{k}{\isacharsemicolon}{\kern0pt}\ {\isasymforall}\isabound{i}{\isacharless}{\kern0pt}\isafree{ar}\ \isavar{k}{\isachardot}{\kern0pt}\ \isaconst{rkof}\ \isavar{Pr}\ \isavar{s}\ {\isacharparenleft}{\kern0pt}\isavar{ts}\ {\isacharbang}{\kern0pt}\ \isabound{i}{\isacharparenright}{\kern0pt}\ {\isacharparenleft}{\kern0pt}\isavar{ns}\ {\isacharbang}{\kern0pt}\ \isabound{i}{\isacharparenright}{\kern0pt}{\isacharsemicolon}{\kern0pt}\ {\isasymlbrace}\isavar{P}{\isasymrbrace}\ {\isasymle}\ \isavar{s}{\isacharsemicolon}{\kern0pt}\ \isavar{Pr}\ \isavar{P}\ {\isacharbraceleft}{\kern0pt}{\isacharbar}{\kern0pt}\isafree{ante}\ \isavar{k}\ {\isacharparenleft}{\kern0pt}\isaconst{map}\ \isaconst{trm{\isacharunderscore}{\kern0pt}num}\ \isavar{ns}{\isacharparenright}{\kern0pt}{\isacharbar}{\kern0pt}{\isacharbraceright}{\kern0pt}\ \isavar{b}{\isasymrbrakk}\ {\isasymLongrightarrow}\ \isaconst{rkof}\ \isavar{Pr}\ {\isacharparenleft}{\kern0pt}\isaconst{Suc}\ \isavar{s}{\isacharparenright}{\kern0pt}\ {\isacharparenleft}{\kern0pt}\isavar{t}\ \isactrlbold {\isasymcdot}\ \isavar{b}{\isacharparenright}{\kern0pt}\ {\isasymlbrace}\isaconst{True}{\isasymrbrace}}%
}%
\SNIP{Hybrids-Paper-Statements:setup:b69174ab8105f4cd+1-0-0}{%
hps{\isacharunderscore}{\kern0pt}prefer\ {\isacharbrackleft}{\kern0pt}{\isachardoublequote}{\kern0pt}grk{\isacharunderscore}{\kern0pt}ex{\isacharunderscore}{\kern0pt}A{\isadigit{0}}{\isachardoublequote}{\kern0pt}{\isacharcomma}{\kern0pt}\ {\isachardoublequote}{\kern0pt}grk{\isacharunderscore}{\kern0pt}ex{\isacharunderscore}{\kern0pt}id{\isachardoublequote}{\kern0pt}{\isacharcomma}{\kern0pt}\ {\isachardoublequote}{\kern0pt}gpg{\isacharunderscore}{\kern0pt}ctl{\isacharunderscore}{\kern0pt}PiNN{\isachardoublequote}{\kern0pt}{\isacharbrackright}{\kern0pt}%
}%
\SNIP{Hybrids-Paper-Statements:setup:b69174ab8105f4cd+1-0}{%
\isakeywordONE{setup}\isamarkupfalse%
\ {\Cartouche{Hybrids-Paper-Statements:setup:b69174ab8105f4cd+1}{0}{0}}%
\endisatagML
{\isafoldML}%
\isadelimML%
}%
\SNIP{Hybrids-Paper-Statements:context:gsig-0}{%
\isakeywordONE{context}\isamarkupfalse%
\ gsig%
}%
\SNIP{Hybrids-Paper-Statements:thm:W-allq-0}{%
\isakeywordONE{thm}\isamarkupfalse%
\ W{\isacharunderscore}{\kern0pt}allq%
\isanewline%
}%
\SNIP{Hybrids-Paper-Statements:thm:W-allq-1}{%
\isa{\isafree{W}\ {\isacharparenleft}{\kern0pt}\isaconst{allq}\ \isavar{b}{\isacharparenright}{\kern0pt}\ {\isacharequal}{\kern0pt}\ \isafree{W}\ \isavar{b}}%
}%
\SNIP{Hybrids-Paper-Statements:thm:W-lift-0}{%
\isakeywordONE{thm}\isamarkupfalse%
\ W{\isacharunderscore}{\kern0pt}lift%
\isanewline%
}%
\SNIP{Hybrids-Paper-Statements:thm:W-lift-1}{%
\isa{\isafree{W}\ \isavar{c}\ {\isasymLongrightarrow}\ \isafree{W}\ {\isacharparenleft}{\kern0pt}\isaconst{lift}\ \isavar{v}\ \isavar{n}\ \isavar{c}{\isacharparenright}{\kern0pt}}%
}%
\SNIP{Hybrids-Paper-Statements:thm:grk-W-spine-0}{%
\isakeywordONE{thm}\isamarkupfalse%
\ grk{\isacharunderscore}{\kern0pt}W{\isacharunderscore}{\kern0pt}spine%
\isanewline%
}%
\SNIP{Hybrids-Paper-Statements:thm:grk-W-spine-1}{%
\isa{\isafree{W}\ {\isacharparenleft}{\kern0pt}\isaconst{app{\isacharunderscore}{\kern0pt}spine}\ \isavar{t}\ \isavar{us}{\isacharparenright}{\kern0pt}\ {\isacharequal}{\kern0pt}\ {\isacharparenleft}{\kern0pt}\isafree{W}\ \isavar{t}\ {\isasymand}\ {\isacharparenleft}{\kern0pt}{\isasymforall}\isabound{u}{\isasymin}\isaconst{set}\ \isavar{us}{\isachardot}{\kern0pt}\ \isafree{W}\ \isabound{u}{\isacharparenright}{\kern0pt}{\isacharparenright}{\kern0pt}}%
}%
\SNIP{Hybrids-Paper-Statements:thm:rim-hyp-Wlv-0}{%
\isakeywordONE{thm}\isamarkupfalse%
\ rim{\isacharunderscore}{\kern0pt}hyp{\isacharunderscore}{\kern0pt}Wlv%
\isanewline%
}%
\SNIP{Hybrids-Paper-Statements:thm:rim-hyp-Wlv-1}{%
\isa{{\isasymlbrakk}{\isasymAnd}\isabound{D}\ \isabound{x}\ \isabound{x{\isacharprime}{\kern0pt}}\ \isabound{w}\ \isabound{es}\ \isabound{b}{\isachardot}{\kern0pt}\ {\isasymlbrakk}\isaconst{rim{\isacharunderscore}{\kern0pt}tsz}\ \isabound{D}\ {\isacharless}{\kern0pt}\ \isavar{L}{\isacharsemicolon}{\kern0pt}\ \isafree{W}\ \isabound{x}{\isacharsemicolon}{\kern0pt}\ \isafree{W}\ \isabound{x{\isacharprime}{\kern0pt}}{\isacharsemicolon}{\kern0pt}\ \isafree{W}\ \isabound{w}{\isacharsemicolon}{\kern0pt}\ {\isasymforall}\isabound{e}{\isasymin}\isaconst{set}\ \isabound{es}{\isachardot}{\kern0pt}\ \isafree{W}\ \isabound{e}{\isacharsemicolon}{\kern0pt}\ \isafree{W}\ \isabound{b}{\isasymrbrakk}\ {\isasymLongrightarrow}\ \isafree{W}\ {\isacharparenleft}{\kern0pt}\isavar{imp}\ \isabound{D}\ \isabound{x}\ \isabound{x{\isacharprime}{\kern0pt}}\ \isabound{w}\ \isabound{es}\ \isabound{b}{\isacharparenright}{\kern0pt}{\isacharsemicolon}{\kern0pt}\ \isaconst{rim{\isacharunderscore}{\kern0pt}tsz}\ \isavar{X}\ {\isasymle}\ \isavar{L}{\isacharsemicolon}{\kern0pt}\ {\isasymforall}\isabound{e}{\isasymin}\isaconst{set}\ \isavar{{\isasymrho}}{\isachardot}{\kern0pt}\ \isafree{W}\ \isabound{e}{\isacharsemicolon}{\kern0pt}\ \isafree{W}\ \isavar{x}{\isacharsemicolon}{\kern0pt}\ \isafree{W}\ \isavar{x{\isacharprime}{\kern0pt}}{\isacharsemicolon}{\kern0pt}\ \isafree{W}\ \isavar{w}{\isasymrbrakk}\ {\isasymLongrightarrow}\ \isafree{W}\ {\isacharparenleft}{\kern0pt}\isaconst{rim{\isacharunderscore}{\kern0pt}hyp}\ \isavar{imp}\ \isavar{X}\ \isavar{{\isasymtau}}\ \isavar{{\isasymrho}}\ \isavar{x}\ \isavar{x{\isacharprime}{\kern0pt}}\ \isavar{w}{\isacharparenright}{\kern0pt}}%
}%
\SNIP{Hybrids-Paper-Statements:thm:rim-per-Wlv-0}{%
\isakeywordONE{thm}\isamarkupfalse%
\ rim{\isacharunderscore}{\kern0pt}per{\isacharunderscore}{\kern0pt}Wlv%
\isanewline%
}%
\SNIP{Hybrids-Paper-Statements:thm:rim-per-Wlv-1}{%
\isa{{\isasymlbrakk}{\isasymAnd}\isabound{D}\ \isabound{x}\ \isabound{x{\isacharprime}{\kern0pt}}\ \isabound{w}\ \isabound{es}\ \isabound{b}{\isachardot}{\kern0pt}\ {\isasymlbrakk}\isaconst{rim{\isacharunderscore}{\kern0pt}tsz}\ \isabound{D}\ {\isacharless}{\kern0pt}\ \isavar{L}{\isacharsemicolon}{\kern0pt}\ \isafree{W}\ \isabound{x}{\isacharsemicolon}{\kern0pt}\ \isafree{W}\ \isabound{x{\isacharprime}{\kern0pt}}{\isacharsemicolon}{\kern0pt}\ \isafree{W}\ \isabound{w}{\isacharsemicolon}{\kern0pt}\ {\isasymforall}\isabound{e}{\isasymin}\isaconst{set}\ \isabound{es}{\isachardot}{\kern0pt}\ \isafree{W}\ \isabound{e}{\isacharsemicolon}{\kern0pt}\ \isafree{W}\ \isabound{b}{\isasymrbrakk}\ {\isasymLongrightarrow}\ \isafree{W}\ {\isacharparenleft}{\kern0pt}\isavar{imp}\ \isabound{D}\ \isabound{x}\ \isabound{x{\isacharprime}{\kern0pt}}\ \isabound{w}\ \isabound{es}\ \isabound{b}{\isacharparenright}{\kern0pt}{\isacharsemicolon}{\kern0pt}\ \isaconst{rim{\isacharunderscore}{\kern0pt}tsz}\ \isavar{X}\ {\isasymle}\ \isavar{L}{\isacharsemicolon}{\kern0pt}\ {\isasymforall}\isabound{e}{\isasymin}\isaconst{set}\ \isavar{{\isasymrho}}{\isachardot}{\kern0pt}\ \isafree{W}\ \isabound{e}{\isacharsemicolon}{\kern0pt}\ \isafree{W}\ \isavar{z}{\isacharsemicolon}{\kern0pt}\ \isafree{W}\ \isavar{z{\isacharprime}{\kern0pt}}{\isasymrbrakk}\ {\isasymLongrightarrow}\ \isafree{W}\ {\isacharparenleft}{\kern0pt}\isaconst{rim{\isacharunderscore}{\kern0pt}per}\ \isavar{imp}\ \isavar{X}\ \isavar{{\isasymtau}}\ \isavar{{\isasymrho}}\ \isavar{z}\ \isavar{z{\isacharprime}{\kern0pt}}{\isacharparenright}{\kern0pt}}%
}%
\SNIP{Hybrids-Paper-Statements:thm:rim-W-cmApp-0}{%
\isakeywordONE{thm}\isamarkupfalse%
\ rim{\isacharunderscore}{\kern0pt}W{\isacharunderscore}{\kern0pt}cmApp%
\isanewline%
}%
\SNIP{Hybrids-Paper-Statements:thm:rim-W-cmApp-1}{%
\isa{{\isasymlbrakk}\isafree{W}\ \isavar{a}{\isacharsemicolon}{\kern0pt}\ \isafree{W}\ \isavar{b}{\isasymrbrakk}\ {\isasymLongrightarrow}\ \isafree{W}\ {\isacharparenleft}{\kern0pt}\isaconst{rga{\isachardot}{\kern0pt}cmApp}\ \isavar{a}\ \isavar{b}{\isacharparenright}{\kern0pt}}%
}%
\SNIP{Hybrids-Paper-Statements:thm:rim-W-cmLk-0}{%
\isakeywordONE{thm}\isamarkupfalse%
\ rim{\isacharunderscore}{\kern0pt}W{\isacharunderscore}{\kern0pt}cmLk%
\isanewline%
}%
\SNIP{Hybrids-Paper-Statements:thm:rim-W-cmLk-1}{%
\isa{{\isasymforall}\isabound{e}{\isasymin}\isaconst{set}\ \isavar{{\isasymrho}}{\isachardot}{\kern0pt}\ \isafree{W}\ \isabound{e}\ {\isasymLongrightarrow}\ \isafree{W}\ {\isacharparenleft}{\kern0pt}\isaconst{rga{\isachardot}{\kern0pt}cmLk}\ \isavar{{\isasymrho}}\ \isavar{i}{\isacharparenright}{\kern0pt}}%
}%
\SNIP{Hybrids-Paper-Statements:thm:rim-W-cmVal-0}{%
\isakeywordONE{thm}\isamarkupfalse%
\ rim{\isacharunderscore}{\kern0pt}W{\isacharunderscore}{\kern0pt}cmVal%
\isanewline%
}%
\SNIP{Hybrids-Paper-Statements:thm:rim-W-cmVal-1}{%
\isa{{\isasymlbrakk}\isafree{W}\ \isavar{a}{\isacharsemicolon}{\kern0pt}\ \isafree{W}\ \isavar{b}{\isasymrbrakk}\ {\isasymLongrightarrow}\ \isafree{W}\ {\isacharparenleft}{\kern0pt}\isaconst{rga{\isachardot}{\kern0pt}cmVal}\ \isavar{a}\ \isavar{b}{\isacharparenright}{\kern0pt}}%
}%
\SNIP{Hybrids-Paper-Statements:thm:rim-W-dfP-0}{%
\isakeywordONE{thm}\isamarkupfalse%
\ rim{\isacharunderscore}{\kern0pt}W{\isacharunderscore}{\kern0pt}dfP%
\isanewline%
}%
\SNIP{Hybrids-Paper-Statements:thm:rim-W-dfP-1}{%
\isa{\isafree{W}\ \isavar{a}\ {\isasymLongrightarrow}\ \isafree{W}\ {\isacharparenleft}{\kern0pt}\isaconst{rga{\isachardot}{\kern0pt}dfP{\isadigit{0}}}\ \isavar{a}{\isacharparenright}{\kern0pt}\isasep\isanewline%
}%
\SNIP{Hybrids-Paper-Statements:thm:rim-W-dfP-2}{%
\isafree{W}\ \isavar{a}\ {\isasymLongrightarrow}\ \isafree{W}\ {\isacharparenleft}{\kern0pt}\isaconst{rga{\isachardot}{\kern0pt}dfP{\isadigit{1}}}\ \isavar{a}{\isacharparenright}{\kern0pt}}%
}%
\SNIP{Hybrids-Paper-Statements:thm:rim-W-gmkC-0}{%
\isakeywordONE{thm}\isamarkupfalse%
\ rim{\isacharunderscore}{\kern0pt}W{\isacharunderscore}{\kern0pt}gmkC%
\isanewline%
}%
\SNIP{Hybrids-Paper-Statements:thm:rim-W-gmkC-1}{%
\isa{{\isasymforall}\isabound{e}{\isasymin}\isaconst{set}\ \isavar{{\isasymrho}}{\isachardot}{\kern0pt}\ \isafree{W}\ \isabound{e}\ {\isasymLongrightarrow}\ \isafree{W}\ {\isacharparenleft}{\kern0pt}\isaconst{rga{\isachardot}{\kern0pt}gmkC}\ \isavar{t}\ \isavar{{\isasymrho}}{\isacharparenright}{\kern0pt}}%
}%
\SNIP{Hybrids-Paper-Statements:thm:rim-mat-W-0}{%
\isakeywordONE{thm}\isamarkupfalse%
\ rim{\isacharunderscore}{\kern0pt}mat{\isacharunderscore}{\kern0pt}W%
\isanewline%
}%
\SNIP{Hybrids-Paper-Statements:thm:rim-mat-W-1}{%
\isa{{\isasymlbrakk}{\isasymforall}\isabound{e}{\isasymin}\isaconst{set}\ \isavar{{\isasymrho}}{\isachardot}{\kern0pt}\ \isafree{W}\ \isabound{e}{\isacharsemicolon}{\kern0pt}\ \isafree{W}\ \isavar{x}{\isacharsemicolon}{\kern0pt}\ \isafree{W}\ \isavar{x{\isacharprime}{\kern0pt}}{\isacharsemicolon}{\kern0pt}\ \isafree{W}\ \isavar{w}{\isasymrbrakk}\ {\isasymLongrightarrow}\ \isafree{W}\ {\isacharparenleft}{\kern0pt}\isaconst{gmk{\isacharunderscore}{\kern0pt}mat}\ \isavar{X}\ \isavar{{\isasymtau}}\ \isavar{{\isasymrho}}\ \isavar{x}\ \isavar{x{\isacharprime}{\kern0pt}}\ \isavar{w}{\isacharparenright}{\kern0pt}}%
}%
\SNIP{Hybrids-Paper-Statements:context:sri-host+2-0}{%
\isakeywordONE{context}\isamarkupfalse%
\ sri{\isacharunderscore}{\kern0pt}host%
}%
\SNIP{Hybrids-Paper-Statements:thm:X-mono-0}{%
\isakeywordONE{thm}\isamarkupfalse%
\ X{\isacharunderscore}{\kern0pt}mono%
\isanewline%
}%
\SNIP{Hybrids-Paper-Statements:thm:X-mono-1}{%
\isa{{\isasymlbrakk}\isaconst{set}\ \isavar{P}\ {\isasymsubseteq}\ \isaconst{set}\ \isavar{P{\isacharprime}{\kern0pt}}{\isacharsemicolon}{\kern0pt}\ \isafree{X}\ \isavar{P}\ \isavar{{\isasymGamma}}\ \isavar{c}{\isasymrbrakk}\ {\isasymLongrightarrow}\ \isafree{X}\ \isavar{P{\isacharprime}{\kern0pt}}\ \isavar{{\isasymGamma}}\ \isavar{c}}%
}%
\SNIP{Hybrids-Paper-Statements:thm:X-wff-0}{%
\isakeywordONE{thm}\isamarkupfalse%
\ X{\isacharunderscore}{\kern0pt}wff%
\isanewline%
}%
\SNIP{Hybrids-Paper-Statements:thm:X-wff-1}{%
\isa{{\isasymlbrakk}{\isasymAnd}\isabound{{\isasymGamma}{\isacharprime}{\kern0pt}}\ \isabound{c{\isacharprime}{\kern0pt}}{\isachardot}{\kern0pt}\ \isavar{P}\ {\isasymC}{\isasymlbrakk}\isabound{{\isasymGamma}{\isacharprime}{\kern0pt}}\ {\isasymturnstile}\ \isabound{c{\isacharprime}{\kern0pt}}{\isasymrbrakk}\ {\isasymLongrightarrow}\ \isaconst{wftx}\ \isafree{E}\ \isabound{c{\isacharprime}{\kern0pt}}{\isacharsemicolon}{\kern0pt}\ \isafree{X}\ \isavar{P}\ \isavar{{\isasymGamma}}\ \isavar{c}{\isasymrbrakk}\ {\isasymLongrightarrow}\ \isaconst{wftx}\ \isafree{E}\ \isavar{c}}%
}%
\SNIP{Hybrids-Paper-Statements:thm:grk-cbody-bsub-0}{%
\isakeywordONE{thm}\isamarkupfalse%
\ grk{\isacharunderscore}{\kern0pt}cbody{\isacharunderscore}{\kern0pt}bsub%
\isanewline%
}%
\SNIP{Hybrids-Paper-Statements:thm:grk-cbody-bsub-1}{%
\isa{\isaconst{bsub}\ \isavar{Y}\ {\isacharparenleft}{\kern0pt}\isaconst{sri{\isacharunderscore}{\kern0pt}F}\ \isavar{k}\ {\isacharparenleft}{\kern0pt}\isaconst{replicate}\ \isavar{n}\ \isactrlbold v\isactrlsub {\isadigit{0}}{\isacharparenright}{\kern0pt}\ {\isacharparenleft}{\kern0pt}{\isasymupharpoonleft}{\isacharparenleft}{\kern0pt}\isactrlbold {\isadigit{0}}\ \isactrlbold {\isacharequal}{\kern0pt}\ \isactrlbold n{\isadigit{1}}{\isacharparenright}{\kern0pt}{\isacharparenright}{\kern0pt}{\isacharparenright}{\kern0pt}\ {\isacharequal}{\kern0pt}\ \isaconst{sri{\isacharunderscore}{\kern0pt}F}\ \isavar{k}\ {\isacharparenleft}{\kern0pt}\isaconst{replicate}\ \isavar{n}\ \isavar{Y}{\isacharparenright}{\kern0pt}\ {\isacharparenleft}{\kern0pt}\isactrlbold {\isadigit{0}}\ \isactrlbold {\isacharequal}{\kern0pt}\ \isactrlbold n{\isadigit{1}}{\isacharparenright}{\kern0pt}}%
}%
\SNIP{Hybrids-Paper-Statements:thm:grk-cfix-step1-0}{%
\isakeywordONE{thm}\isamarkupfalse%
\ grk{\isacharunderscore}{\kern0pt}cfix{\isacharunderscore}{\kern0pt}step{\isadigit{1}}%
\isanewline%
}%
\SNIP{Hybrids-Paper-Statements:thm:grk-cfix-step1-1}{%
\isa{\isavar{k}\ {\isasymin}\ \isafree{E}\ {\isasymLongrightarrow}\ \isaconst{hstepx}\ \isafree{E}\ {\isacharparenleft}{\kern0pt}\isaconst{grk{\isacharunderscore}{\kern0pt}cfix}\ \isavar{k}{\isacharparenright}{\kern0pt}\ {\isacharparenleft}{\kern0pt}\isaconst{grk{\isacharunderscore}{\kern0pt}cbody}\ \isavar{k}\ \isactrlbold {\isasymcdot}\ \isaconst{grk{\isacharunderscore}{\kern0pt}cfix}\ \isavar{k}{\isacharparenright}{\kern0pt}}%
}%
\SNIP{Hybrids-Paper-Statements:thm:grk-cfix-step2-0}{%
\isakeywordONE{thm}\isamarkupfalse%
\ grk{\isacharunderscore}{\kern0pt}cfix{\isacharunderscore}{\kern0pt}step{\isadigit{2}}%
\isanewline%
}%
\SNIP{Hybrids-Paper-Statements:thm:grk-cfix-step2-1}{%
\isa{\isavar{k}\ {\isasymin}\ \isafree{E}\ {\isasymLongrightarrow}\ \isaconst{hstepx}\ \isafree{E}\ {\isacharparenleft}{\kern0pt}\isaconst{grk{\isacharunderscore}{\kern0pt}cbody}\ \isavar{k}\ \isactrlbold {\isasymcdot}\ \isaconst{grk{\isacharunderscore}{\kern0pt}cfix}\ \isavar{k}{\isacharparenright}{\kern0pt}\ {\isacharparenleft}{\kern0pt}\isaconst{sri{\isacharunderscore}{\kern0pt}F}\ \isavar{k}\ {\isacharparenleft}{\kern0pt}\isaconst{replicate}\ {\isacharparenleft}{\kern0pt}\isafree{ar}\ \isavar{k}{\isacharparenright}{\kern0pt}\ {\isacharparenleft}{\kern0pt}\isaconst{grk{\isacharunderscore}{\kern0pt}cfix}\ \isavar{k}{\isacharparenright}{\kern0pt}{\isacharparenright}{\kern0pt}\ {\isacharparenleft}{\kern0pt}\isactrlbold {\isadigit{0}}\ \isactrlbold {\isacharequal}{\kern0pt}\ \isactrlbold n{\isadigit{1}}{\isacharparenright}{\kern0pt}{\isacharparenright}{\kern0pt}}%
}%
\SNIP{Hybrids-Paper-Statements:thm:rkh-A-0}{%
\isakeywordONE{thm}\isamarkupfalse%
\ rkh{\isacharunderscore}{\kern0pt}A%
\isanewline%
}%
\SNIP{Hybrids-Paper-Statements:thm:rkh-A-1}{%
\isa{\isaconst{rkh}\ \isavar{L}\ \isavar{Kp}\ {\isacharparenleft}{\kern0pt}\isaconst{Suc}\ \isavar{s}{\isacharparenright}{\kern0pt}\ \isactrlbold A\ {\isacharparenleft}{\kern0pt}\isaconst{rkhR}\ \isaconst{rhA}{\isacharparenright}{\kern0pt}}%
}%
\SNIP{Hybrids-Paper-Statements:thm:rkh-I-0}{%
\isakeywordONE{thm}\isamarkupfalse%
\ rkh{\isacharunderscore}{\kern0pt}I%
\isanewline%
}%
\SNIP{Hybrids-Paper-Statements:thm:rkh-I-1}{%
\isa{{\isasymlbrakk}\isavar{k}\ {\isasymin}\ \isafree{E}{\isacharsemicolon}{\kern0pt}\ \isavar{Kp}\ \isavar{k}{\isasymrbrakk}\ {\isasymLongrightarrow}\ \isaconst{rkh}\ \isavar{L}\ \isavar{Kp}\ {\isacharparenleft}{\kern0pt}\isaconst{Suc}\ \isavar{s}{\isacharparenright}{\kern0pt}\ {\isacharparenleft}{\kern0pt}\isaconst{sri{\isacharunderscore}{\kern0pt}c}\ \isavar{k}{\isacharparenright}{\kern0pt}\ {\isacharparenleft}{\kern0pt}\isaconst{rkhI}\ \isavar{k}\ {\isacharbrackleft}{\kern0pt}{\isacharbrackright}{\kern0pt}{\isacharparenright}{\kern0pt}}%
}%
\SNIP{Hybrids-Paper-Statements:thm:rkh-Iapp-0}{%
\isakeywordONE{thm}\isamarkupfalse%
\ rkh{\isacharunderscore}{\kern0pt}Iapp%
\isanewline%
}%
\SNIP{Hybrids-Paper-Statements:thm:rkh-Iapp-1}{%
\isa{{\isasymlbrakk}\isaconst{rkh}\ \isavar{L}\ \isavar{Kp}\ \isavar{s}\ \isavar{t}\ {\isacharparenleft}{\kern0pt}\isaconst{rkhI}\ \isavar{k}\ \isavar{ts}{\isacharparenright}{\kern0pt}{\isacharsemicolon}{\kern0pt}\ \isaconst{length}\ \isavar{ts}\ {\isacharless}{\kern0pt}\ \isafree{ar}\ \isavar{k}{\isasymrbrakk}\ {\isasymLongrightarrow}\ \isaconst{rkh}\ \isavar{L}\ \isavar{Kp}\ {\isacharparenleft}{\kern0pt}\isaconst{Suc}\ \isavar{s}{\isacharparenright}{\kern0pt}\ {\isacharparenleft}{\kern0pt}\isavar{t}\ \isactrlbold {\isasymcdot}\ \isavar{u}{\isacharparenright}{\kern0pt}\ {\isacharparenleft}{\kern0pt}\isaconst{rkhI}\ \isavar{k}\ {\isacharparenleft}{\kern0pt}\isavar{ts}\ {\isacharat}{\kern0pt}\ {\isacharbrackleft}{\kern0pt}\isavar{u}{\isacharbrackright}{\kern0pt}{\isacharparenright}{\kern0pt}{\isacharparenright}{\kern0pt}}%
}%
\SNIP{Hybrids-Paper-Statements:thm:rkh-R-0}{%
\isakeywordONE{thm}\isamarkupfalse%
\ rkh{\isacharunderscore}{\kern0pt}R%
\isanewline%
}%
\SNIP{Hybrids-Paper-Statements:thm:rkh-R-1}{%
\isa{\isaconst{rkh}\ \isavar{L}\ \isavar{Kp}\ {\isacharparenleft}{\kern0pt}\isaconst{Suc}\ \isavar{s}{\isacharparenright}{\kern0pt}\ \isactrlbold R\ {\isacharparenleft}{\kern0pt}\isaconst{rkhR}\ \isaconst{rhR{\isadigit{0}}}{\isacharparenright}{\kern0pt}}%
}%
\SNIP{Hybrids-Paper-Statements:thm:rkh-Rgh-inv-0}{%
\isakeywordONE{thm}\isamarkupfalse%
\ rkh{\isacharunderscore}{\kern0pt}Rgh{\isacharunderscore}{\kern0pt}inv%
\isanewline%
}%
\SNIP{Hybrids-Paper-Statements:thm:rkh-Rgh-inv-1}{%
\isa{\isaconst{rkh}\ \isavar{L}\ \isavar{Kp}\ \isavar{s}\ {\isacharparenleft}{\kern0pt}\isactrlbold R\ \isactrlbold {\isasymcdot}\ \isavar{g}\ \isactrlbold {\isasymcdot}\ \isavar{h}{\isacharparenright}{\kern0pt}\ \isavar{w}\ {\isasymLongrightarrow}\ \isavar{w}\ {\isacharequal}{\kern0pt}\ \isaconst{rkhR}\ {\isacharparenleft}{\kern0pt}\isaconst{rhR{\isadigit{2}}}\ \isavar{g}\ \isavar{h}{\isacharparenright}{\kern0pt}}%
}%
\SNIP{Hybrids-Paper-Statements:thm:rkh-appLam-0}{%
\isakeywordONE{thm}\isamarkupfalse%
\ rkh{\isacharunderscore}{\kern0pt}appLam%
\isanewline%
}%
\SNIP{Hybrids-Paper-Statements:thm:rkh-appLam-1}{%
\isa{{\isasymlbrakk}\isaconst{rkh}\ \isavar{L}\ \isavar{Kp}\ \isavar{s}\ \isavar{t}\ {\isacharparenleft}{\kern0pt}\isaconst{rkhR}\ {\isacharparenleft}{\kern0pt}\isaconst{rhLam}\ \isavar{b}{\isacharparenright}{\kern0pt}{\isacharparenright}{\kern0pt}{\isacharsemicolon}{\kern0pt}\ \isaconst{rkh}\ \isavar{L}\ \isavar{Kp}\ \isavar{s}\ {\isacharparenleft}{\kern0pt}\isaconst{bsub}\ \isavar{u}\ \isavar{b}{\isacharparenright}{\kern0pt}\ \isavar{w}{\isasymrbrakk}\ {\isasymLongrightarrow}\ \isaconst{rkh}\ \isavar{L}\ \isavar{Kp}\ {\isacharparenleft}{\kern0pt}\isaconst{Suc}\ \isavar{s}{\isacharparenright}{\kern0pt}\ {\isacharparenleft}{\kern0pt}\isavar{t}\ \isactrlbold {\isasymcdot}\ \isavar{u}{\isacharparenright}{\kern0pt}\ \isavar{w}}%
}%
\SNIP{Hybrids-Paper-Statements:thm:rkh-appR0-0}{%
\isakeywordONE{thm}\isamarkupfalse%
\ rkh{\isacharunderscore}{\kern0pt}appR{\isadigit{0}}%
\isanewline%
}%
\SNIP{Hybrids-Paper-Statements:thm:rkh-appR0-1}{%
\isa{{\isasymlbrakk}\isaconst{rkh}\ \isavar{L}\ \isavar{Kp}\ \isavar{s}\ \isavar{t}\ {\isacharparenleft}{\kern0pt}\isaconst{rkhR}\ {\isacharparenleft}{\kern0pt}\isaconst{rhR{\isadigit{2}}}\ \isavar{g}\ \isavar{h}{\isacharparenright}{\kern0pt}{\isacharparenright}{\kern0pt}{\isacharsemicolon}{\kern0pt}\ \isaconst{rko}\ \isavar{L}\ \isavar{Kp}\ \isavar{s}\ \isavar{m}\ {\isadigit{0}}{\isacharsemicolon}{\kern0pt}\ \isaconst{rkh}\ \isavar{L}\ \isavar{Kp}\ \isavar{s}\ \isavar{g}\ \isavar{w}{\isasymrbrakk}\ {\isasymLongrightarrow}\ \isaconst{rkh}\ \isavar{L}\ \isavar{Kp}\ {\isacharparenleft}{\kern0pt}\isaconst{Suc}\ \isavar{s}{\isacharparenright}{\kern0pt}\ {\isacharparenleft}{\kern0pt}\isavar{t}\ \isactrlbold {\isasymcdot}\ \isavar{m}{\isacharparenright}{\kern0pt}\ \isavar{w}}%
}%
\SNIP{Hybrids-Paper-Statements:thm:rkh-appR1-0}{%
\isakeywordONE{thm}\isamarkupfalse%
\ rkh{\isacharunderscore}{\kern0pt}appR{\isadigit{1}}%
\isanewline%
}%
\SNIP{Hybrids-Paper-Statements:thm:rkh-appR1-1}{%
\isa{\isaconst{rkh}\ \isavar{L}\ \isavar{Kp}\ \isavar{s}\ \isavar{t}\ {\isacharparenleft}{\kern0pt}\isaconst{rkhR}\ \isaconst{rhR{\isadigit{0}}}{\isacharparenright}{\kern0pt}\ {\isasymLongrightarrow}\ \isaconst{rkh}\ \isavar{L}\ \isavar{Kp}\ {\isacharparenleft}{\kern0pt}\isaconst{Suc}\ \isavar{s}{\isacharparenright}{\kern0pt}\ {\isacharparenleft}{\kern0pt}\isavar{t}\ \isactrlbold {\isasymcdot}\ \isavar{g}{\isacharparenright}{\kern0pt}\ {\isacharparenleft}{\kern0pt}\isaconst{rkhR}\ {\isacharparenleft}{\kern0pt}\isaconst{rhR{\isadigit{1}}}\ \isavar{g}{\isacharparenright}{\kern0pt}{\isacharparenright}{\kern0pt}}%
}%
\SNIP{Hybrids-Paper-Statements:thm:rkh-appR2-0}{%
\isakeywordONE{thm}\isamarkupfalse%
\ rkh{\isacharunderscore}{\kern0pt}appR{\isadigit{2}}%
\isanewline%
}%
\SNIP{Hybrids-Paper-Statements:thm:rkh-appR2-1}{%
\isa{\isaconst{rkh}\ \isavar{L}\ \isavar{Kp}\ \isavar{s}\ \isavar{t}\ {\isacharparenleft}{\kern0pt}\isaconst{rkhR}\ {\isacharparenleft}{\kern0pt}\isaconst{rhR{\isadigit{1}}}\ \isavar{g}{\isacharparenright}{\kern0pt}{\isacharparenright}{\kern0pt}\ {\isasymLongrightarrow}\ \isaconst{rkh}\ \isavar{L}\ \isavar{Kp}\ {\isacharparenleft}{\kern0pt}\isaconst{Suc}\ \isavar{s}{\isacharparenright}{\kern0pt}\ {\isacharparenleft}{\kern0pt}\isavar{t}\ \isactrlbold {\isasymcdot}\ \isavar{h}{\isacharparenright}{\kern0pt}\ {\isacharparenleft}{\kern0pt}\isaconst{rkhR}\ {\isacharparenleft}{\kern0pt}\isaconst{rhR{\isadigit{2}}}\ \isavar{g}\ \isavar{h}{\isacharparenright}{\kern0pt}{\isacharparenright}{\kern0pt}}%
}%
\SNIP{Hybrids-Paper-Statements:thm:rkh-appRS-0}{%
\isakeywordONE{thm}\isamarkupfalse%
\ rkh{\isacharunderscore}{\kern0pt}appRS%
\isanewline%
}%
\SNIP{Hybrids-Paper-Statements:thm:rkh-appRS-1}{%
\isa{{\isasymlbrakk}\isaconst{rkh}\ \isavar{L}\ \isavar{Kp}\ \isavar{s}\ \isavar{t}\ {\isacharparenleft}{\kern0pt}\isaconst{rkhR}\ {\isacharparenleft}{\kern0pt}\isaconst{rhR{\isadigit{2}}}\ \isavar{g}\ \isavar{h}{\isacharparenright}{\kern0pt}{\isacharparenright}{\kern0pt}{\isacharsemicolon}{\kern0pt}\ \isaconst{rko}\ \isavar{L}\ \isavar{Kp}\ \isavar{s}\ \isavar{m}\ {\isacharparenleft}{\kern0pt}\isaconst{Suc}\ \isavar{k}{\isacharparenright}{\kern0pt}{\isacharsemicolon}{\kern0pt}\ \isaconst{rkh}\ \isavar{L}\ \isavar{Kp}\ \isavar{s}\ {\isacharparenleft}{\kern0pt}\isavar{h}\ \isactrlbold {\isasymcdot}\ {\isacharparenleft}{\kern0pt}\isactrlbold n\isavar{k}{\isacharparenright}{\kern0pt}\ \isactrlbold {\isasymcdot}\ {\isacharparenleft}{\kern0pt}\isactrlbold R\ \isactrlbold {\isasymcdot}\ \isavar{g}\ \isactrlbold {\isasymcdot}\ \isavar{h}\ \isactrlbold {\isasymcdot}\ {\isacharparenleft}{\kern0pt}\isactrlbold n\isavar{k}{\isacharparenright}{\kern0pt}{\isacharparenright}{\kern0pt}{\isacharparenright}{\kern0pt}\ \isavar{w}{\isasymrbrakk}\ {\isasymLongrightarrow}\ \isaconst{rkh}\ \isavar{L}\ \isavar{Kp}\ {\isacharparenleft}{\kern0pt}\isaconst{Suc}\ \isavar{s}{\isacharparenright}{\kern0pt}\ {\isacharparenleft}{\kern0pt}\isavar{t}\ \isactrlbold {\isasymcdot}\ \isavar{m}{\isacharparenright}{\kern0pt}\ \isavar{w}}%
}%
\SNIP{Hybrids-Paper-Statements:thm:rkh-app-inv-0}{%
\isakeywordONE{thm}\isamarkupfalse%
\ rkh{\isacharunderscore}{\kern0pt}app{\isacharunderscore}{\kern0pt}inv%
\isanewline%
}%
\SNIP{Hybrids-Paper-Statements:thm:rkh-app-inv-1}{%
\isa{\isaconst{rkh}\ \isavar{L}\ \isavar{Kp}\ \isavar{s}\ {\isacharparenleft}{\kern0pt}\isavar{t}\ \isactrlbold {\isasymcdot}\ \isavar{u}{\isacharparenright}{\kern0pt}\ \isavar{w}\ {\isasymLongrightarrow}\ {\isasymexists}\isabound{s{\isacharprime}{\kern0pt}}{\isachardot}{\kern0pt}\ \isavar{s}\ {\isacharequal}{\kern0pt}\ \isaconst{Suc}\ \isabound{s{\isacharprime}{\kern0pt}}\ {\isasymand}\ {\isacharparenleft}{\kern0pt}\isaconst{rkh}\ \isavar{L}\ \isavar{Kp}\ \isabound{s{\isacharprime}{\kern0pt}}\ \isavar{t}\ {\isacharparenleft}{\kern0pt}\isaconst{rkhR}\ \isaconst{rhR{\isadigit{0}}}{\isacharparenright}{\kern0pt}\ {\isasymand}\ \isavar{w}\ {\isacharequal}{\kern0pt}\ \isaconst{rkhR}\ {\isacharparenleft}{\kern0pt}\isaconst{rhR{\isadigit{1}}}\ \isavar{u}{\isacharparenright}{\kern0pt}\ {\isasymor}\ {\isacharparenleft}{\kern0pt}{\isasymexists}\isabound{g}{\isachardot}{\kern0pt}\ \isaconst{rkh}\ \isavar{L}\ \isavar{Kp}\ \isabound{s{\isacharprime}{\kern0pt}}\ \isavar{t}\ {\isacharparenleft}{\kern0pt}\isaconst{rkhR}\ {\isacharparenleft}{\kern0pt}\isaconst{rhR{\isadigit{1}}}\ \isabound{g}{\isacharparenright}{\kern0pt}{\isacharparenright}{\kern0pt}\ {\isasymand}\ \isavar{w}\ {\isacharequal}{\kern0pt}\ \isaconst{rkhR}\ {\isacharparenleft}{\kern0pt}\isaconst{rhR{\isadigit{2}}}\ \isabound{g}\ \isavar{u}{\isacharparenright}{\kern0pt}{\isacharparenright}{\kern0pt}\ {\isasymor}\ {\isacharparenleft}{\kern0pt}{\isasymexists}\isabound{b}{\isachardot}{\kern0pt}\ \isaconst{rkh}\ \isavar{L}\ \isavar{Kp}\ \isabound{s{\isacharprime}{\kern0pt}}\ \isavar{t}\ {\isacharparenleft}{\kern0pt}\isaconst{rkhR}\ {\isacharparenleft}{\kern0pt}\isaconst{rhLam}\ \isabound{b}{\isacharparenright}{\kern0pt}{\isacharparenright}{\kern0pt}\ {\isasymand}\ \isaconst{rkh}\ \isavar{L}\ \isavar{Kp}\ \isabound{s{\isacharprime}{\kern0pt}}\ {\isacharparenleft}{\kern0pt}\isaconst{bsub}\ \isavar{u}\ \isabound{b}{\isacharparenright}{\kern0pt}\ \isavar{w}{\isacharparenright}{\kern0pt}\ {\isasymor}\ {\isacharparenleft}{\kern0pt}{\isasymexists}\isabound{g}\ \isabound{h}{\isachardot}{\kern0pt}\ \isaconst{rkh}\ \isavar{L}\ \isavar{Kp}\ \isabound{s{\isacharprime}{\kern0pt}}\ \isavar{t}\ {\isacharparenleft}{\kern0pt}\isaconst{rkhR}\ {\isacharparenleft}{\kern0pt}\isaconst{rhR{\isadigit{2}}}\ \isabound{g}\ \isabound{h}{\isacharparenright}{\kern0pt}{\isacharparenright}{\kern0pt}\ {\isasymand}\ \isaconst{rko}\ \isavar{L}\ \isavar{Kp}\ \isabound{s{\isacharprime}{\kern0pt}}\ \isavar{u}\ {\isadigit{0}}\ {\isasymand}\ \isaconst{rkh}\ \isavar{L}\ \isavar{Kp}\ \isabound{s{\isacharprime}{\kern0pt}}\ \isabound{g}\ \isavar{w}{\isacharparenright}{\kern0pt}\ {\isasymor}\ {\isacharparenleft}{\kern0pt}{\isasymexists}\isabound{g}\ \isabound{h}\ \isabound{k}{\isachardot}{\kern0pt}\ \isaconst{rkh}\ \isavar{L}\ \isavar{Kp}\ \isabound{s{\isacharprime}{\kern0pt}}\ \isavar{t}\ {\isacharparenleft}{\kern0pt}\isaconst{rkhR}\ {\isacharparenleft}{\kern0pt}\isaconst{rhR{\isadigit{2}}}\ \isabound{g}\ \isabound{h}{\isacharparenright}{\kern0pt}{\isacharparenright}{\kern0pt}\ {\isasymand}\ \isaconst{rko}\ \isavar{L}\ \isavar{Kp}\ \isabound{s{\isacharprime}{\kern0pt}}\ \isavar{u}\ {\isacharparenleft}{\kern0pt}\isaconst{Suc}\ \isabound{k}{\isacharparenright}{\kern0pt}\ {\isasymand}\ \isaconst{rkh}\ \isavar{L}\ \isavar{Kp}\ \isabound{s{\isacharprime}{\kern0pt}}\ {\isacharparenleft}{\kern0pt}\isabound{h}\ \isactrlbold {\isasymcdot}\ {\isacharparenleft}{\kern0pt}\isactrlbold n\isabound{k}{\isacharparenright}{\kern0pt}\ \isactrlbold {\isasymcdot}\ {\isacharparenleft}{\kern0pt}\isactrlbold R\ \isactrlbold {\isasymcdot}\ \isabound{g}\ \isactrlbold {\isasymcdot}\ \isabound{h}\ \isactrlbold {\isasymcdot}\ {\isacharparenleft}{\kern0pt}\isactrlbold n\isabound{k}{\isacharparenright}{\kern0pt}{\isacharparenright}{\kern0pt}{\isacharparenright}{\kern0pt}\ \isavar{w}{\isacharparenright}{\kern0pt}\ {\isasymor}\ {\isacharparenleft}{\kern0pt}{\isasymexists}\isabound{k}\ \isabound{ts}{\isachardot}{\kern0pt}\ \isaconst{rkh}\ \isavar{L}\ \isavar{Kp}\ \isabound{s{\isacharprime}{\kern0pt}}\ \isavar{t}\ {\isacharparenleft}{\kern0pt}\isaconst{rkhI}\ \isabound{k}\ \isabound{ts}{\isacharparenright}{\kern0pt}\ {\isasymand}\ \isaconst{length}\ \isabound{ts}\ {\isacharless}{\kern0pt}\ \isafree{ar}\ \isabound{k}\ {\isasymand}\ \isavar{w}\ {\isacharequal}{\kern0pt}\ \isaconst{rkhI}\ \isabound{k}\ {\isacharparenleft}{\kern0pt}\isabound{ts}\ {\isacharat}{\kern0pt}\ {\isacharbrackleft}{\kern0pt}\isavar{u}{\isacharbrackright}{\kern0pt}{\isacharparenright}{\kern0pt}{\isacharparenright}{\kern0pt}{\isacharparenright}{\kern0pt}}%
}%
\SNIP{Hybrids-Paper-Statements:thm:rkh-c-inv-0}{%
\isakeywordONE{thm}\isamarkupfalse%
\ rkh{\isacharunderscore}{\kern0pt}c{\isacharunderscore}{\kern0pt}inv%
\isanewline%
}%
\SNIP{Hybrids-Paper-Statements:thm:rkh-c-inv-1}{%
\isa{{\isasymlbrakk}\isaconst{rkh}\ \isavar{L}\ \isavar{Kp}\ \isavar{s}\ {\isacharparenleft}{\kern0pt}\isaconst{sri{\isacharunderscore}{\kern0pt}c}\ \isavar{k}{\isacharparenright}{\kern0pt}\ \isavar{w}{\isacharsemicolon}{\kern0pt}\ \isavar{k}\ {\isasymin}\ \isafree{E}{\isasymrbrakk}\ {\isasymLongrightarrow}\ \isavar{w}\ {\isacharequal}{\kern0pt}\ \isaconst{rkhI}\ \isavar{k}\ {\isacharbrackleft}{\kern0pt}{\isacharbrackright}{\kern0pt}\ {\isasymand}\ \isavar{Kp}\ \isavar{k}}%
}%
\SNIP{Hybrids-Paper-Statements:thm:rkh-det-excl-0}{%
\isakeywordONE{thm}\isamarkupfalse%
\ rkh{\isacharunderscore}{\kern0pt}det{\isacharunderscore}{\kern0pt}excl%
\isanewline%
}%
\SNIP{Hybrids-Paper-Statements:thm:rkh-det-excl-1}{%
\isa{\isaconst{rkh}\ \isavar{L}\ \isavar{Kp}\ \isavar{s}\ \isavar{t}\ \isavar{w}\ {\isasymLongrightarrow}\ {\isacharparenleft}{\kern0pt}{\isasymforall}\isabound{s{\isacharprime}{\kern0pt}}\ \isabound{w{\isacharprime}{\kern0pt}}{\isachardot}{\kern0pt}\ \isaconst{rkh}\ \isavar{L}\ \isavar{Kp}\ \isabound{s{\isacharprime}{\kern0pt}}\ \isavar{t}\ \isabound{w{\isacharprime}{\kern0pt}}\ {\isasymlongrightarrow}\ \isabound{w{\isacharprime}{\kern0pt}}\ {\isacharequal}{\kern0pt}\ \isavar{w}{\isacharparenright}{\kern0pt}\ {\isasymand}\ {\isacharparenleft}{\kern0pt}{\isasymforall}\isabound{s{\isacharprime}{\kern0pt}}\ \isabound{r}{\isachardot}{\kern0pt}\ {\isasymnot}\ \isaconst{rko}\ \isavar{L}\ \isavar{Kp}\ \isabound{s{\isacharprime}{\kern0pt}}\ \isavar{t}\ \isabound{r}{\isacharparenright}{\kern0pt}}%
}%
\SNIP{Hybrids-Paper-Statements:thm:rkh-kI-0}{%
\isakeywordONE{thm}\isamarkupfalse%
\ rkh{\isacharunderscore}{\kern0pt}kI%
\isanewline%
}%
\SNIP{Hybrids-Paper-Statements:thm:rkh-kI-1}{%
\isa{\isaconst{rkh}\ \isavar{L}\ \isavar{Kp}\ \isavar{s}\ \isavar{t}\ {\isacharparenleft}{\kern0pt}\isaconst{rkhI}\ \isavar{k}\ \isavar{ts}{\isacharparenright}{\kern0pt}\ {\isasymLongrightarrow}\ \isavar{k}\ {\isasymin}\ \isafree{E}\ {\isasymand}\ \isavar{Kp}\ \isavar{k}\ {\isasymand}\ \isaconst{length}\ \isavar{ts}\ {\isasymle}\ \isafree{ar}\ \isavar{k}}%
}%
\SNIP{Hybrids-Paper-Statements:thm:rkh-lam-0}{%
\isakeywordONE{thm}\isamarkupfalse%
\ rkh{\isacharunderscore}{\kern0pt}lam%
\isanewline%
}%
\SNIP{Hybrids-Paper-Statements:thm:rkh-lam-1}{%
\isa{\isaconst{rkh}\ \isavar{L}\ \isavar{Kp}\ {\isacharparenleft}{\kern0pt}\isaconst{Suc}\ \isavar{s}{\isacharparenright}{\kern0pt}\ {\isacharparenleft}{\kern0pt}\isactrlbold {\isasymlambda}\isavar{b}{\isacharparenright}{\kern0pt}\ {\isacharparenleft}{\kern0pt}\isaconst{rkhR}\ {\isacharparenleft}{\kern0pt}\isaconst{rhLam}\ \isavar{b}{\isacharparenright}{\kern0pt}{\isacharparenright}{\kern0pt}}%
}%
\SNIP{Hybrids-Paper-Statements:thm:rkh-lam-inv-0}{%
\isakeywordONE{thm}\isamarkupfalse%
\ rkh{\isacharunderscore}{\kern0pt}lam{\isacharunderscore}{\kern0pt}inv%
\isanewline%
}%
\SNIP{Hybrids-Paper-Statements:thm:rkh-lam-inv-1}{%
\isa{\isaconst{rkh}\ \isavar{L}\ \isavar{Kp}\ \isavar{s}\ {\isacharparenleft}{\kern0pt}\isactrlbold {\isasymlambda}\isavar{b}{\isacharparenright}{\kern0pt}\ \isavar{w}\ {\isasymLongrightarrow}\ \isavar{w}\ {\isacharequal}{\kern0pt}\ \isaconst{rkhR}\ {\isacharparenleft}{\kern0pt}\isaconst{rhLam}\ \isavar{b}{\isacharparenright}{\kern0pt}}%
}%
\SNIP{Hybrids-Paper-Statements:thm:rkh-mono-0}{%
\isakeywordONE{thm}\isamarkupfalse%
\ rkh{\isacharunderscore}{\kern0pt}mono%
\isanewline%
}%
\SNIP{Hybrids-Paper-Statements:thm:rkh-mono-1}{%
\isa{{\isasymlbrakk}\isaconst{rkh}\ \isavar{L}\ \isavar{Kp}\ \isavar{s}\ \isavar{t}\ \isavar{w}{\isacharsemicolon}{\kern0pt}\ \isavar{s}\ {\isasymle}\ \isavar{s{\isacharprime}{\kern0pt}}{\isasymrbrakk}\ {\isasymLongrightarrow}\ \isaconst{rkh}\ \isavar{L}\ \isavar{Kp}\ \isavar{s{\isacharprime}{\kern0pt}}\ \isavar{t}\ \isavar{w}}%
}%
\SNIP{Hybrids-Paper-Statements:thm:rkh-spine-cI-0}{%
\isakeywordONE{thm}\isamarkupfalse%
\ rkh{\isacharunderscore}{\kern0pt}spine{\isacharunderscore}{\kern0pt}cI%
\isanewline%
}%
\SNIP{Hybrids-Paper-Statements:thm:rkh-spine-cI-1}{%
\isa{{\isasymlbrakk}\isavar{k}\ {\isasymin}\ \isafree{E}{\isacharsemicolon}{\kern0pt}\ \isavar{Kp}\ \isavar{k}{\isacharsemicolon}{\kern0pt}\ \isaconst{length}\ \isavar{ts}\ {\isasymle}\ \isafree{ar}\ \isavar{k}{\isasymrbrakk}\ {\isasymLongrightarrow}\ \isaconst{rkh}\ \isavar{L}\ \isavar{Kp}\ {\isacharparenleft}{\kern0pt}\isaconst{Suc}\ {\isacharparenleft}{\kern0pt}\isaconst{length}\ \isavar{ts}{\isacharparenright}{\kern0pt}{\isacharparenright}{\kern0pt}\ {\isacharparenleft}{\kern0pt}\isaconst{app{\isacharunderscore}{\kern0pt}spine}\ {\isacharparenleft}{\kern0pt}\isaconst{sri{\isacharunderscore}{\kern0pt}c}\ \isavar{k}{\isacharparenright}{\kern0pt}\ \isavar{ts}{\isacharparenright}{\kern0pt}\ {\isacharparenleft}{\kern0pt}\isaconst{rkhI}\ \isavar{k}\ \isavar{ts}{\isacharparenright}{\kern0pt}}%
}%
\SNIP{Hybrids-Paper-Statements:thm:rkh-spine-c-inv-0}{%
\isakeywordONE{thm}\isamarkupfalse%
\ rkh{\isacharunderscore}{\kern0pt}spine{\isacharunderscore}{\kern0pt}c{\isacharunderscore}{\kern0pt}inv%
\isanewline%
}%
\SNIP{Hybrids-Paper-Statements:thm:rkh-spine-c-inv-1}{%
\isa{{\isasymlbrakk}\isavar{k}\ {\isasymin}\ \isafree{E}{\isacharsemicolon}{\kern0pt}\ \isaconst{rkh}\ \isavar{L}\ \isavar{Kp}\ \isavar{s}\ {\isacharparenleft}{\kern0pt}\isaconst{app{\isacharunderscore}{\kern0pt}spine}\ {\isacharparenleft}{\kern0pt}\isaconst{sri{\isacharunderscore}{\kern0pt}c}\ \isavar{k}{\isacharparenright}{\kern0pt}\ \isavar{ts}{\isacharparenright}{\kern0pt}\ \isavar{w}{\isasymrbrakk}\ {\isasymLongrightarrow}\ \isavar{w}\ {\isacharequal}{\kern0pt}\ \isaconst{rkhI}\ \isavar{k}\ \isavar{ts}}%
}%
\SNIP{Hybrids-Paper-Statements:thm:rkh-subf-stable-0}{%
\isakeywordONE{thm}\isamarkupfalse%
\ rkh{\isacharunderscore}{\kern0pt}subf{\isacharunderscore}{\kern0pt}stable%
\isanewline%
}%
\SNIP{Hybrids-Paper-Statements:thm:rkh-subf-stable-1}{%
\isa{{\isasymlbrakk}\isaconst{rkh}\ \isavar{L}\ \isavar{Kp}\ \isavar{s}\ \isavar{t}\ \isavar{w}{\isacharsemicolon}{\kern0pt}\ \isaconst{sri{\isacharunderscore}{\kern0pt}ws}\ \isavar{{\isasymsigma}}{\isasymrbrakk}\ {\isasymLongrightarrow}\ {\isasymexists}\isabound{s{\isadigit{2}}}{\isachardot}{\kern0pt}\ \isaconst{rkh}\ \isavar{L}\ \isavar{Kp}\ \isabound{s{\isadigit{2}}}\ {\isacharparenleft}{\kern0pt}\isavar{{\isasymsigma}}\ {\isasymdownharpoonleft}\ \isavar{t}{\isacharparenright}{\kern0pt}\ {\isacharparenleft}{\kern0pt}\isaconst{kdsubf}\ \isavar{{\isasymsigma}}\ \isavar{w}{\isacharparenright}{\kern0pt}}%
}%
\SNIP{Hybrids-Paper-Statements:thm:rko-0I-0}{%
\isakeywordONE{thm}\isamarkupfalse%
\ rko{\isacharunderscore}{\kern0pt}{\isadigit{0}}I%
\isanewline%
}%
\SNIP{Hybrids-Paper-Statements:thm:rko-0I-1}{%
\isa{\isaconst{rko}\ \isavar{L}\ \isavar{Kp}\ {\isacharparenleft}{\kern0pt}\isaconst{Suc}\ \isavar{s}{\isacharparenright}{\kern0pt}\ \isactrlbold {\isadigit{0}}\ {\isadigit{0}}}%
}%
\SNIP{Hybrids-Paper-Statements:thm:rko-0-inv-0}{%
\isakeywordONE{thm}\isamarkupfalse%
\ rko{\isacharunderscore}{\kern0pt}{\isadigit{0}}{\isacharunderscore}{\kern0pt}inv%
\isanewline%
}%
\SNIP{Hybrids-Paper-Statements:thm:rko-0-inv-1}{%
\isa{\isaconst{rko}\ \isavar{L}\ \isavar{Kp}\ \isavar{s}\ \isactrlbold {\isadigit{0}}\ \isavar{r}\ {\isasymLongrightarrow}\ \isavar{r}\ {\isacharequal}{\kern0pt}\ {\isadigit{0}}}%
}%
\SNIP{Hybrids-Paper-Statements:thm:rko-Aapp-inv-0}{%
\isakeywordONE{thm}\isamarkupfalse%
\ rko{\isacharunderscore}{\kern0pt}Aapp{\isacharunderscore}{\kern0pt}inv%
\isanewline%
}%
\SNIP{Hybrids-Paper-Statements:thm:rko-Aapp-inv-1}{%
\isa{{\isasymlbrakk}\isaconst{rkT}\ \isavar{s}\ {\isacharparenleft}{\kern0pt}\isactrlbold A\ \isactrlbold {\isasymcdot}\ \isavar{u}{\isacharparenright}{\kern0pt}\ \isavar{r}{\isacharsemicolon}{\kern0pt}\ {\isasymAnd}\isabound{s{\isacharprime}{\kern0pt}}\ \isabound{P}{\isachardot}{\kern0pt}\ {\isasymlbrakk}{\isasymlbrace}\isabound{P}{\isasymrbrace}\ {\isasymle}\ \isabound{s{\isacharprime}{\kern0pt}}{\isacharsemicolon}{\kern0pt}\ \isabound{P}\ {\isasymP}{\isasymlbrakk}{\isacharbraceleft}{\kern0pt}{\isacharbar}{\kern0pt}\isactrlbold v\isactrlsub {\isadigit{0}}\ \isactrlbold N{\isacharbar}{\kern0pt}{\isacharbraceright}{\kern0pt}\ {\isasymturnstile}\ {\isacharparenleft}{\kern0pt}{\isasymupharpoonleft}\isavar{u}{\isacharparenright}{\kern0pt}\ \isactrlbold {\isasymcdot}\ \isactrlbold v\isactrlsub {\isadigit{0}}{\isasymrbrakk}{\isacharsemicolon}{\kern0pt}\ {\isasymforall}\isabound{n}{\isachardot}{\kern0pt}\ {\isasymexists}\isabound{sn}{\isachardot}{\kern0pt}\ \isaconst{rkT}\ \isabound{sn}\ {\isacharparenleft}{\kern0pt}\isavar{u}\ \isactrlbold {\isasymcdot}\ {\isacharparenleft}{\kern0pt}\isactrlbold n\isabound{n}{\isacharparenright}{\kern0pt}{\isacharparenright}{\kern0pt}\ {\isasymlbrace}\isaconst{True}{\isasymrbrace}{\isacharsemicolon}{\kern0pt}\ \isavar{r}\ {\isacharequal}{\kern0pt}\ {\isasymlbrace}\isaconst{True}{\isasymrbrace}{\isasymrbrakk}\ {\isasymLongrightarrow}\ \isavar{thesis}{\isacharsemicolon}{\kern0pt}\ {\isasymAnd}\isabound{i}\ \isabound{P}\ \isabound{si}{\isachardot}{\kern0pt}\ {\isasymlbrakk}\isabound{P}\ {\isasymP}{\isasymlbrakk}{\isasymemptyset}\ {\isasymturnstile}\ \isactrlbold {\isasymnot}\isavar{u}\ \isactrlbold {\isasymcdot}\ {\isacharparenleft}{\kern0pt}\isactrlbold n\isabound{i}{\isacharparenright}{\kern0pt}{\isasymrbrakk}{\isacharsemicolon}{\kern0pt}\ \isaconst{rkT}\ \isabound{si}\ {\isacharparenleft}{\kern0pt}\isavar{u}\ \isactrlbold {\isasymcdot}\ {\isacharparenleft}{\kern0pt}\isactrlbold n\isabound{i}{\isacharparenright}{\kern0pt}{\isacharparenright}{\kern0pt}\ {\isasymlbrace}\isaconst{False}{\isasymrbrace}{\isacharsemicolon}{\kern0pt}\ \isavar{r}\ {\isacharequal}{\kern0pt}\ {\isasymlbrace}\isaconst{False}{\isasymrbrace}{\isasymrbrakk}\ {\isasymLongrightarrow}\ \isavar{thesis}{\isasymrbrakk}\ {\isasymLongrightarrow}\ \isavar{thesis}}%
}%
\SNIP{Hybrids-Paper-Statements:thm:rko-allF-0}{%
\isakeywordONE{thm}\isamarkupfalse%
\ rko{\isacharunderscore}{\kern0pt}allF%
\isanewline%
}%
\SNIP{Hybrids-Paper-Statements:thm:rko-allF-1}{%
\isa{{\isasymlbrakk}\isaconst{rkh}\ \isavar{L}\ \isavar{Kp}\ \isavar{s}\ \isavar{t}\ {\isacharparenleft}{\kern0pt}\isaconst{rkhR}\ \isaconst{rhA}{\isacharparenright}{\kern0pt}{\isacharsemicolon}{\kern0pt}\ {\isasymlbrace}\isavar{P}{\isasymrbrace}\ {\isasymle}\ \isavar{s}{\isacharsemicolon}{\kern0pt}\ \isavar{P}\ {\isasymP}{\isasymlbrakk}{\isasymemptyset}\ {\isasymturnstile}\ \isactrlbold {\isasymnot}\isavar{u}\ \isactrlbold {\isasymcdot}\ {\isacharparenleft}{\kern0pt}\isactrlbold n\isavar{i}{\isacharparenright}{\kern0pt}{\isasymrbrakk}{\isacharsemicolon}{\kern0pt}\ {\isasymexists}\isabound{si}{\isachardot}{\kern0pt}\ \isaconst{rko}\ \isavar{L}\ \isavar{Kp}\ \isabound{si}\ {\isacharparenleft}{\kern0pt}\isavar{u}\ \isactrlbold {\isasymcdot}\ {\isacharparenleft}{\kern0pt}\isactrlbold n\isavar{i}{\isacharparenright}{\kern0pt}{\isacharparenright}{\kern0pt}\ {\isasymlbrace}\isaconst{False}{\isasymrbrace}{\isasymrbrakk}\ {\isasymLongrightarrow}\ \isaconst{rko}\ \isavar{L}\ \isavar{Kp}\ {\isacharparenleft}{\kern0pt}\isaconst{Suc}\ \isavar{s}{\isacharparenright}{\kern0pt}\ {\isacharparenleft}{\kern0pt}\isavar{t}\ \isactrlbold {\isasymcdot}\ \isavar{u}{\isacharparenright}{\kern0pt}\ {\isasymlbrace}\isaconst{False}{\isasymrbrace}}%
}%
\SNIP{Hybrids-Paper-Statements:thm:rko-allT-0}{%
\isakeywordONE{thm}\isamarkupfalse%
\ rko{\isacharunderscore}{\kern0pt}allT%
\isanewline%
}%
\SNIP{Hybrids-Paper-Statements:thm:rko-allT-1}{%
\isa{{\isasymlbrakk}\isaconst{rkh}\ \isavar{L}\ \isavar{Kp}\ \isavar{s}\ \isavar{t}\ {\isacharparenleft}{\kern0pt}\isaconst{rkhR}\ \isaconst{rhA}{\isacharparenright}{\kern0pt}{\isacharsemicolon}{\kern0pt}\ {\isasymlbrace}\isavar{P}{\isasymrbrace}\ {\isasymle}\ \isavar{s}{\isacharsemicolon}{\kern0pt}\ \isavar{P}\ {\isasymP}{\isasymlbrakk}{\isacharbraceleft}{\kern0pt}{\isacharbar}{\kern0pt}\isactrlbold v\isactrlsub {\isadigit{0}}\ \isactrlbold N{\isacharbar}{\kern0pt}{\isacharbraceright}{\kern0pt}\ {\isasymturnstile}\ {\isacharparenleft}{\kern0pt}{\isasymupharpoonleft}\isavar{u}{\isacharparenright}{\kern0pt}\ \isactrlbold {\isasymcdot}\ \isactrlbold v\isactrlsub {\isadigit{0}}{\isasymrbrakk}{\isacharsemicolon}{\kern0pt}\ {\isasymforall}\isabound{n}{\isachardot}{\kern0pt}\ {\isasymexists}\isabound{sn}{\isachardot}{\kern0pt}\ \isaconst{rko}\ \isavar{L}\ \isavar{Kp}\ \isabound{sn}\ {\isacharparenleft}{\kern0pt}\isavar{u}\ \isactrlbold {\isasymcdot}\ {\isacharparenleft}{\kern0pt}\isactrlbold n\isabound{n}{\isacharparenright}{\kern0pt}{\isacharparenright}{\kern0pt}\ {\isasymlbrace}\isaconst{True}{\isasymrbrace}{\isasymrbrakk}\ {\isasymLongrightarrow}\ \isaconst{rko}\ \isavar{L}\ \isavar{Kp}\ {\isacharparenleft}{\kern0pt}\isaconst{Suc}\ \isavar{s}{\isacharparenright}{\kern0pt}\ {\isacharparenleft}{\kern0pt}\isavar{t}\ \isactrlbold {\isasymcdot}\ \isavar{u}{\isacharparenright}{\kern0pt}\ {\isasymlbrace}\isaconst{True}{\isasymrbrace}}%
}%
\SNIP{Hybrids-Paper-Statements:thm:rko-appLam-0}{%
\isakeywordONE{thm}\isamarkupfalse%
\ rko{\isacharunderscore}{\kern0pt}appLam%
\isanewline%
}%
\SNIP{Hybrids-Paper-Statements:thm:rko-appLam-1}{%
\isa{{\isasymlbrakk}\isaconst{rkh}\ \isavar{L}\ \isavar{Kp}\ \isavar{s}\ \isavar{t}\ {\isacharparenleft}{\kern0pt}\isaconst{rkhR}\ {\isacharparenleft}{\kern0pt}\isaconst{rhLam}\ \isavar{b}{\isacharparenright}{\kern0pt}{\isacharparenright}{\kern0pt}{\isacharsemicolon}{\kern0pt}\ \isaconst{rko}\ \isavar{L}\ \isavar{Kp}\ \isavar{s}\ {\isacharparenleft}{\kern0pt}\isaconst{bsub}\ \isavar{u}\ \isavar{b}{\isacharparenright}{\kern0pt}\ \isavar{r}{\isasymrbrakk}\ {\isasymLongrightarrow}\ \isaconst{rko}\ \isavar{L}\ \isavar{Kp}\ {\isacharparenleft}{\kern0pt}\isaconst{Suc}\ \isavar{s}{\isacharparenright}{\kern0pt}\ {\isacharparenleft}{\kern0pt}\isavar{t}\ \isactrlbold {\isasymcdot}\ \isavar{u}{\isacharparenright}{\kern0pt}\ \isavar{r}}%
}%
\SNIP{Hybrids-Paper-Statements:thm:rko-appR0-0}{%
\isakeywordONE{thm}\isamarkupfalse%
\ rko{\isacharunderscore}{\kern0pt}appR{\isadigit{0}}%
\isanewline%
}%
\SNIP{Hybrids-Paper-Statements:thm:rko-appR0-1}{%
\isa{{\isasymlbrakk}\isaconst{rkh}\ \isavar{L}\ \isavar{Kp}\ \isavar{s}\ \isavar{t}\ {\isacharparenleft}{\kern0pt}\isaconst{rkhR}\ {\isacharparenleft}{\kern0pt}\isaconst{rhR{\isadigit{2}}}\ \isavar{g}\ \isavar{h}{\isacharparenright}{\kern0pt}{\isacharparenright}{\kern0pt}{\isacharsemicolon}{\kern0pt}\ \isaconst{rko}\ \isavar{L}\ \isavar{Kp}\ \isavar{s}\ \isavar{m}\ {\isadigit{0}}{\isacharsemicolon}{\kern0pt}\ \isaconst{rko}\ \isavar{L}\ \isavar{Kp}\ \isavar{s}\ \isavar{g}\ \isavar{r}{\isasymrbrakk}\ {\isasymLongrightarrow}\ \isaconst{rko}\ \isavar{L}\ \isavar{Kp}\ {\isacharparenleft}{\kern0pt}\isaconst{Suc}\ \isavar{s}{\isacharparenright}{\kern0pt}\ {\isacharparenleft}{\kern0pt}\isavar{t}\ \isactrlbold {\isasymcdot}\ \isavar{m}{\isacharparenright}{\kern0pt}\ \isavar{r}}%
}%
\SNIP{Hybrids-Paper-Statements:thm:rko-appRS-0}{%
\isakeywordONE{thm}\isamarkupfalse%
\ rko{\isacharunderscore}{\kern0pt}appRS%
\isanewline%
}%
\SNIP{Hybrids-Paper-Statements:thm:rko-appRS-1}{%
\isa{{\isasymlbrakk}\isaconst{rkh}\ \isavar{L}\ \isavar{Kp}\ \isavar{s}\ \isavar{t}\ {\isacharparenleft}{\kern0pt}\isaconst{rkhR}\ {\isacharparenleft}{\kern0pt}\isaconst{rhR{\isadigit{2}}}\ \isavar{g}\ \isavar{h}{\isacharparenright}{\kern0pt}{\isacharparenright}{\kern0pt}{\isacharsemicolon}{\kern0pt}\ \isaconst{rko}\ \isavar{L}\ \isavar{Kp}\ \isavar{s}\ \isavar{m}\ {\isacharparenleft}{\kern0pt}\isaconst{Suc}\ \isavar{k}{\isacharparenright}{\kern0pt}{\isacharsemicolon}{\kern0pt}\ \isaconst{rko}\ \isavar{L}\ \isavar{Kp}\ \isavar{s}\ {\isacharparenleft}{\kern0pt}\isavar{h}\ \isactrlbold {\isasymcdot}\ {\isacharparenleft}{\kern0pt}\isactrlbold n\isavar{k}{\isacharparenright}{\kern0pt}\ \isactrlbold {\isasymcdot}\ {\isacharparenleft}{\kern0pt}\isactrlbold R\ \isactrlbold {\isasymcdot}\ \isavar{g}\ \isactrlbold {\isasymcdot}\ \isavar{h}\ \isactrlbold {\isasymcdot}\ {\isacharparenleft}{\kern0pt}\isactrlbold n\isavar{k}{\isacharparenright}{\kern0pt}{\isacharparenright}{\kern0pt}{\isacharparenright}{\kern0pt}\ \isavar{r}{\isasymrbrakk}\ {\isasymLongrightarrow}\ \isaconst{rko}\ \isavar{L}\ \isavar{Kp}\ {\isacharparenleft}{\kern0pt}\isaconst{Suc}\ \isavar{s}{\isacharparenright}{\kern0pt}\ {\isacharparenleft}{\kern0pt}\isavar{t}\ \isactrlbold {\isasymcdot}\ \isavar{m}{\isacharparenright}{\kern0pt}\ \isavar{r}}%
}%
\SNIP{Hybrids-Paper-Statements:thm:rko-app-inv-0}{%
\isakeywordONE{thm}\isamarkupfalse%
\ rko{\isacharunderscore}{\kern0pt}app{\isacharunderscore}{\kern0pt}inv%
\isanewline%
}%
\SNIP{Hybrids-Paper-Statements:thm:rko-app-inv-1}{%
\isa{\isaconst{rko}\ \isavar{L}\ \isavar{Kp}\ \isavar{s}\ {\isacharparenleft}{\kern0pt}\isavar{t}\ \isactrlbold {\isasymcdot}\ \isavar{u}{\isacharparenright}{\kern0pt}\ \isavar{r}\ {\isasymLongrightarrow}\ {\isasymexists}\isabound{s{\isacharprime}{\kern0pt}}{\isachardot}{\kern0pt}\ \isavar{s}\ {\isacharequal}{\kern0pt}\ \isaconst{Suc}\ \isabound{s{\isacharprime}{\kern0pt}}\ {\isasymand}\ {\isacharparenleft}{\kern0pt}{\isacharparenleft}{\kern0pt}{\isasymexists}\isabound{b}{\isachardot}{\kern0pt}\ \isaconst{rkh}\ \isavar{L}\ \isavar{Kp}\ \isabound{s{\isacharprime}{\kern0pt}}\ \isavar{t}\ {\isacharparenleft}{\kern0pt}\isaconst{rkhR}\ {\isacharparenleft}{\kern0pt}\isaconst{rhLam}\ \isabound{b}{\isacharparenright}{\kern0pt}{\isacharparenright}{\kern0pt}\ {\isasymand}\ \isaconst{rko}\ \isavar{L}\ \isavar{Kp}\ \isabound{s{\isacharprime}{\kern0pt}}\ {\isacharparenleft}{\kern0pt}\isaconst{bsub}\ \isavar{u}\ \isabound{b}{\isacharparenright}{\kern0pt}\ \isavar{r}{\isacharparenright}{\kern0pt}\ {\isasymor}\ {\isacharparenleft}{\kern0pt}{\isasymexists}\isabound{g}\ \isabound{h}{\isachardot}{\kern0pt}\ \isaconst{rkh}\ \isavar{L}\ \isavar{Kp}\ \isabound{s{\isacharprime}{\kern0pt}}\ \isavar{t}\ {\isacharparenleft}{\kern0pt}\isaconst{rkhR}\ {\isacharparenleft}{\kern0pt}\isaconst{rhR{\isadigit{2}}}\ \isabound{g}\ \isabound{h}{\isacharparenright}{\kern0pt}{\isacharparenright}{\kern0pt}\ {\isasymand}\ \isaconst{rko}\ \isavar{L}\ \isavar{Kp}\ \isabound{s{\isacharprime}{\kern0pt}}\ \isavar{u}\ {\isadigit{0}}\ {\isasymand}\ \isaconst{rko}\ \isavar{L}\ \isavar{Kp}\ \isabound{s{\isacharprime}{\kern0pt}}\ \isabound{g}\ \isavar{r}{\isacharparenright}{\kern0pt}\ {\isasymor}\ {\isacharparenleft}{\kern0pt}{\isasymexists}\isabound{g}\ \isabound{h}\ \isabound{k}{\isachardot}{\kern0pt}\ \isaconst{rkh}\ \isavar{L}\ \isavar{Kp}\ \isabound{s{\isacharprime}{\kern0pt}}\ \isavar{t}\ {\isacharparenleft}{\kern0pt}\isaconst{rkhR}\ {\isacharparenleft}{\kern0pt}\isaconst{rhR{\isadigit{2}}}\ \isabound{g}\ \isabound{h}{\isacharparenright}{\kern0pt}{\isacharparenright}{\kern0pt}\ {\isasymand}\ \isaconst{rko}\ \isavar{L}\ \isavar{Kp}\ \isabound{s{\isacharprime}{\kern0pt}}\ \isavar{u}\ {\isacharparenleft}{\kern0pt}\isaconst{Suc}\ \isabound{k}{\isacharparenright}{\kern0pt}\ {\isasymand}\ \isaconst{rko}\ \isavar{L}\ \isavar{Kp}\ \isabound{s{\isacharprime}{\kern0pt}}\ {\isacharparenleft}{\kern0pt}\isabound{h}\ \isactrlbold {\isasymcdot}\ {\isacharparenleft}{\kern0pt}\isactrlbold n\isabound{k}{\isacharparenright}{\kern0pt}\ \isactrlbold {\isasymcdot}\ {\isacharparenleft}{\kern0pt}\isactrlbold R\ \isactrlbold {\isasymcdot}\ \isabound{g}\ \isactrlbold {\isasymcdot}\ \isabound{h}\ \isactrlbold {\isasymcdot}\ {\isacharparenleft}{\kern0pt}\isactrlbold n\isabound{k}{\isacharparenright}{\kern0pt}{\isacharparenright}{\kern0pt}{\isacharparenright}{\kern0pt}\ \isavar{r}{\isacharparenright}{\kern0pt}\ {\isasymor}\ \isaconst{rkh}\ \isavar{L}\ \isavar{Kp}\ \isabound{s{\isacharprime}{\kern0pt}}\ \isavar{t}\ {\isacharparenleft}{\kern0pt}\isaconst{rkhR}\ \isaconst{rhA}{\isacharparenright}{\kern0pt}\ {\isasymand}\ \isavar{r}\ {\isacharequal}{\kern0pt}\ {\isasymlbrace}\isaconst{True}{\isasymrbrace}\ {\isasymand}\ {\isacharparenleft}{\kern0pt}{\isasymexists}\isabound{P}{\isachardot}{\kern0pt}\ {\isasymlbrace}\isabound{P}{\isasymrbrace}\ {\isasymle}\ \isabound{s{\isacharprime}{\kern0pt}}\ {\isasymand}\ \isabound{P}\ {\isasymP}{\isasymlbrakk}{\isacharbraceleft}{\kern0pt}{\isacharbar}{\kern0pt}\isactrlbold v\isactrlsub {\isadigit{0}}\ \isactrlbold N{\isacharbar}{\kern0pt}{\isacharbraceright}{\kern0pt}\ {\isasymturnstile}\ {\isacharparenleft}{\kern0pt}{\isasymupharpoonleft}\isavar{u}{\isacharparenright}{\kern0pt}\ \isactrlbold {\isasymcdot}\ \isactrlbold v\isactrlsub {\isadigit{0}}{\isasymrbrakk}{\isacharparenright}{\kern0pt}\ {\isasymand}\ {\isacharparenleft}{\kern0pt}{\isasymforall}\isabound{n}{\isachardot}{\kern0pt}\ {\isasymexists}\isabound{sn}{\isachardot}{\kern0pt}\ \isaconst{rko}\ \isavar{L}\ \isavar{Kp}\ \isabound{sn}\ {\isacharparenleft}{\kern0pt}\isavar{u}\ \isactrlbold {\isasymcdot}\ {\isacharparenleft}{\kern0pt}\isactrlbold n\isabound{n}{\isacharparenright}{\kern0pt}{\isacharparenright}{\kern0pt}\ {\isasymlbrace}\isaconst{True}{\isasymrbrace}{\isacharparenright}{\kern0pt}\ {\isasymor}\ \isaconst{rkh}\ \isavar{L}\ \isavar{Kp}\ \isabound{s{\isacharprime}{\kern0pt}}\ \isavar{t}\ {\isacharparenleft}{\kern0pt}\isaconst{rkhR}\ \isaconst{rhA}{\isacharparenright}{\kern0pt}\ {\isasymand}\ \isavar{r}\ {\isacharequal}{\kern0pt}\ {\isasymlbrace}\isaconst{False}{\isasymrbrace}\ {\isasymand}\ {\isacharparenleft}{\kern0pt}{\isasymexists}\isabound{i}\ \isabound{P}\ \isabound{si}{\isachardot}{\kern0pt}\ {\isasymlbrace}\isabound{P}{\isasymrbrace}\ {\isasymle}\ \isabound{s{\isacharprime}{\kern0pt}}\ {\isasymand}\ \isabound{P}\ {\isasymP}{\isasymlbrakk}{\isasymemptyset}\ {\isasymturnstile}\ \isactrlbold {\isasymnot}\isavar{u}\ \isactrlbold {\isasymcdot}\ {\isacharparenleft}{\kern0pt}\isactrlbold n\isabound{i}{\isacharparenright}{\kern0pt}{\isasymrbrakk}\ {\isasymand}\ \isaconst{rko}\ \isavar{L}\ \isavar{Kp}\ \isabound{si}\ {\isacharparenleft}{\kern0pt}\isavar{u}\ \isactrlbold {\isasymcdot}\ {\isacharparenleft}{\kern0pt}\isactrlbold n\isabound{i}{\isacharparenright}{\kern0pt}{\isacharparenright}{\kern0pt}\ {\isasymlbrace}\isaconst{False}{\isasymrbrace}{\isacharparenright}{\kern0pt}\ {\isasymor}\ {\isacharparenleft}{\kern0pt}{\isasymexists}\isabound{k}\ \isabound{ts}\ \isabound{ns}\ \isabound{P}{\isachardot}{\kern0pt}\ \isaconst{rkh}\ \isavar{L}\ \isavar{Kp}\ \isabound{s{\isacharprime}{\kern0pt}}\ \isavar{t}\ {\isacharparenleft}{\kern0pt}\isaconst{rkhI}\ \isabound{k}\ \isabound{ts}{\isacharparenright}{\kern0pt}\ {\isasymand}\ \isaconst{length}\ \isabound{ts}\ {\isacharequal}{\kern0pt}\ \isafree{ar}\ \isabound{k}\ {\isasymand}\ \isaconst{length}\ \isabound{ns}\ {\isacharequal}{\kern0pt}\ \isafree{ar}\ \isabound{k}\ {\isasymand}\ {\isacharparenleft}{\kern0pt}{\isasymforall}\isabound{i}{\isacharless}{\kern0pt}\isafree{ar}\ \isabound{k}{\isachardot}{\kern0pt}\ \isaconst{rko}\ \isavar{L}\ \isavar{Kp}\ \isabound{s{\isacharprime}{\kern0pt}}\ {\isacharparenleft}{\kern0pt}\isabound{ts}\ {\isacharbang}{\kern0pt}\ \isabound{i}{\isacharparenright}{\kern0pt}\ {\isacharparenleft}{\kern0pt}\isabound{ns}\ {\isacharbang}{\kern0pt}\ \isabound{i}{\isacharparenright}{\kern0pt}{\isacharparenright}{\kern0pt}\ {\isasymand}\ {\isasymlbrace}\isabound{P}{\isasymrbrace}\ {\isasymle}\ \isabound{s{\isacharprime}{\kern0pt}}\ {\isasymand}\ \isabound{P}\ {\isasymP}{\isasymlbrakk}{\isacharbraceleft}{\kern0pt}{\isacharbar}{\kern0pt}\isafree{ante}\ \isabound{k}\ {\isacharparenleft}{\kern0pt}\isaconst{map}\ \isaconst{trm{\isacharunderscore}{\kern0pt}num}\ \isabound{ns}{\isacharparenright}{\kern0pt}{\isacharbar}{\kern0pt}{\isacharbraceright}{\kern0pt}\ {\isasymturnstile}\ \isavar{u}{\isasymrbrakk}\ {\isasymand}\ {\isacharparenleft}{\kern0pt}\isavar{L}\ {\isacharparenleft}{\kern0pt}\isafree{lv}\ \isabound{k}{\isacharparenright}{\kern0pt}\ {\isacharparenleft}{\kern0pt}\isafree{ante}\ \isabound{k}\ {\isacharparenleft}{\kern0pt}\isaconst{map}\ \isaconst{trm{\isacharunderscore}{\kern0pt}num}\ \isabound{ns}{\isacharparenright}{\kern0pt}{\isacharparenright}{\kern0pt}\ {\isasymlongrightarrow}\ {\isacharparenleft}{\kern0pt}{\isasymexists}\isabound{s{\isacharprime}{\kern0pt}{\isacharprime}{\kern0pt}}{\isachardot}{\kern0pt}\ \isaconst{rko}\ \isavar{L}\ \isavar{Kp}\ \isabound{s{\isacharprime}{\kern0pt}{\isacharprime}{\kern0pt}}\ \isavar{u}\ {\isasymlbrace}\isaconst{True}{\isasymrbrace}{\isacharparenright}{\kern0pt}{\isacharparenright}{\kern0pt}\ {\isasymand}\ \isavar{r}\ {\isacharequal}{\kern0pt}\ {\isasymlbrace}\isaconst{True}{\isasymrbrace}{\isacharparenright}{\kern0pt}{\isacharparenright}{\kern0pt}}%
}%
\SNIP{Hybrids-Paper-Statements:thm:rko-beta-app-inv-0}{%
\isakeywordONE{thm}\isamarkupfalse%
\ rko{\isacharunderscore}{\kern0pt}beta{\isacharunderscore}{\kern0pt}app{\isacharunderscore}{\kern0pt}inv%
\isanewline%
}%
\SNIP{Hybrids-Paper-Statements:thm:rko-beta-app-inv-1}{%
\isa{{\isasymlbrakk}\isaconst{rko}\ \isavar{L}\ \isavar{Kp}\ \isavar{s}\ {\isacharparenleft}{\kern0pt}{\isacharparenleft}{\kern0pt}\isactrlbold {\isasymlambda}\isavar{b}{\isacharparenright}{\kern0pt}\ \isactrlbold {\isasymcdot}\ \isavar{u}{\isacharparenright}{\kern0pt}\ \isavar{r}{\isacharsemicolon}{\kern0pt}\ {\isasymAnd}\isabound{s{\isacharprime}{\kern0pt}}{\isachardot}{\kern0pt}\ {\isasymlbrakk}\isavar{s}\ {\isacharequal}{\kern0pt}\ \isaconst{Suc}\ \isabound{s{\isacharprime}{\kern0pt}}{\isacharsemicolon}{\kern0pt}\ \isaconst{rko}\ \isavar{L}\ \isavar{Kp}\ \isabound{s{\isacharprime}{\kern0pt}}\ {\isacharparenleft}{\kern0pt}\isaconst{bsub}\ \isavar{u}\ \isavar{b}{\isacharparenright}{\kern0pt}\ \isavar{r}{\isasymrbrakk}\ {\isasymLongrightarrow}\ \isavar{thesis}{\isasymrbrakk}\ {\isasymLongrightarrow}\ \isavar{thesis}}%
}%
\SNIP{Hybrids-Paper-Statements:thm:rko-bot-0}{%
\isakeywordONE{thm}\isamarkupfalse%
\ rko{\isacharunderscore}{\kern0pt}bot%
\isanewline%
}%
\SNIP{Hybrids-Paper-Statements:thm:rko-bot-1}{%
\isa{\isaconst{rko}\ \isavar{L}\ \isavar{Kp}\ \isavar{s}\ \isactrlbold {\isasymbottom}\ \isavar{r}\ {\isacharequal}{\kern0pt}\ \isaconst{False}}%
}%
\SNIP{Hybrids-Paper-Statements:thm:rko-c-0}{%
\isakeywordONE{thm}\isamarkupfalse%
\ rko{\isacharunderscore}{\kern0pt}c%
\isanewline%
}%
\SNIP{Hybrids-Paper-Statements:thm:rko-c-1}{%
\isa{\isavar{k}\ {\isasymin}\ \isafree{E}\ {\isasymLongrightarrow}\ \isaconst{rko}\ \isavar{L}\ \isavar{Kp}\ \isavar{s}\ {\isacharparenleft}{\kern0pt}\isaconst{sri{\isacharunderscore}{\kern0pt}c}\ \isavar{k}{\isacharparenright}{\kern0pt}\ \isavar{r}\ {\isacharequal}{\kern0pt}\ \isaconst{False}}%
}%
\SNIP{Hybrids-Paper-Statements:thm:rko-eq-inv-0}{%
\isakeywordONE{thm}\isamarkupfalse%
\ rko{\isacharunderscore}{\kern0pt}eq{\isacharunderscore}{\kern0pt}inv%
\isanewline%
}%
\SNIP{Hybrids-Paper-Statements:thm:rko-eq-inv-1}{%
\isa{\isaconst{rko}\ \isavar{L}\ \isavar{Kp}\ \isavar{s}\ {\isacharparenleft}{\kern0pt}\isavar{a}\ \isactrlbold {\isacharequal}{\kern0pt}\ \isavar{b}{\isacharparenright}{\kern0pt}\ \isavar{r}\ {\isasymLongrightarrow}\ {\isasymexists}\isabound{s{\isacharprime}{\kern0pt}}\ \isabound{na}\ \isabound{nb}{\isachardot}{\kern0pt}\ \isavar{s}\ {\isacharequal}{\kern0pt}\ \isaconst{Suc}\ \isabound{s{\isacharprime}{\kern0pt}}\ {\isasymand}\ \isaconst{rko}\ \isavar{L}\ \isavar{Kp}\ \isabound{s{\isacharprime}{\kern0pt}}\ \isavar{a}\ \isabound{na}\ {\isasymand}\ \isaconst{rko}\ \isavar{L}\ \isavar{Kp}\ \isabound{s{\isacharprime}{\kern0pt}}\ \isavar{b}\ \isabound{nb}\ {\isasymand}\ \isavar{r}\ {\isacharequal}{\kern0pt}\ {\isasymlbrace}\isabound{na}\ {\isacharequal}{\kern0pt}\ \isabound{nb}{\isasymrbrace}}%
}%
\SNIP{Hybrids-Paper-Statements:thm:rko-lift-stable-0}{%
\isakeywordONE{thm}\isamarkupfalse%
\ rko{\isacharunderscore}{\kern0pt}lift{\isacharunderscore}{\kern0pt}stable%
\isanewline%
}%
\SNIP{Hybrids-Paper-Statements:thm:rko-lift-stable-1}{%
\isa{\isaconst{rko}\ \isavar{L}\ \isavar{Kp}\ \isavar{s}\ \isavar{Y}\ \isavar{n}\ {\isasymLongrightarrow}\ {\isasymexists}\isabound{s{\isadigit{2}}}{\isachardot}{\kern0pt}\ \isaconst{rko}\ \isavar{L}\ \isavar{Kp}\ \isabound{s{\isadigit{2}}}\ {\isacharparenleft}{\kern0pt}\isaconst{trm{\isacharunderscore}{\kern0pt}lift}\ \isavar{v}\ \isavar{k}\ \isavar{Y}{\isacharparenright}{\kern0pt}\ \isavar{n}}%
}%
\SNIP{Hybrids-Paper-Statements:thm:rko-mono-0}{%
\isakeywordONE{thm}\isamarkupfalse%
\ rko{\isacharunderscore}{\kern0pt}mono%
\isanewline%
}%
\SNIP{Hybrids-Paper-Statements:thm:rko-mono-1}{%
\isa{{\isasymlbrakk}\isaconst{rko}\ \isavar{L}\ \isavar{Kp}\ \isavar{s}\ \isavar{t}\ \isavar{r}{\isacharsemicolon}{\kern0pt}\ \isavar{s}\ {\isasymle}\ \isavar{s{\isacharprime}{\kern0pt}}{\isasymrbrakk}\ {\isasymLongrightarrow}\ \isaconst{rko}\ \isavar{L}\ \isavar{Kp}\ \isavar{s{\isacharprime}{\kern0pt}}\ \isavar{t}\ \isavar{r}}%
}%
\SNIP{Hybrids-Paper-Statements:thm:rko-not-inv-0}{%
\isakeywordONE{thm}\isamarkupfalse%
\ rko{\isacharunderscore}{\kern0pt}not{\isacharunderscore}{\kern0pt}inv%
\isanewline%
}%
\SNIP{Hybrids-Paper-Statements:thm:rko-not-inv-1}{%
\isa{\isaconst{rko}\ \isavar{L}\ \isavar{Kp}\ \isavar{s}\ {\isacharparenleft}{\kern0pt}\isactrlbold {\isasymnot}\isavar{a}{\isacharparenright}{\kern0pt}\ \isavar{r}\ {\isasymLongrightarrow}\ {\isasymexists}\isabound{s{\isacharprime}{\kern0pt}}\ \isabound{b}{\isachardot}{\kern0pt}\ \isavar{s}\ {\isacharequal}{\kern0pt}\ \isaconst{Suc}\ \isabound{s{\isacharprime}{\kern0pt}}\ {\isasymand}\ \isaconst{rko}\ \isavar{L}\ \isavar{Kp}\ \isabound{s{\isacharprime}{\kern0pt}}\ \isavar{a}\ {\isasymlbrace}\isabound{b}{\isasymrbrace}\ {\isasymand}\ \isavar{r}\ {\isacharequal}{\kern0pt}\ {\isasymlbrace}{\isasymnot}\ \isabound{b}{\isasymrbrace}}%
}%
\SNIP{Hybrids-Paper-Statements:thm:rko-numI-0}{%
\isakeywordONE{thm}\isamarkupfalse%
\ rko{\isacharunderscore}{\kern0pt}numI%
\isanewline%
}%
\SNIP{Hybrids-Paper-Statements:thm:rko-numI-1}{%
\isa{\isaconst{rko}\ \isavar{L}\ \isavar{Kp}\ {\isacharparenleft}{\kern0pt}\isaconst{Suc}\ \isavar{k}{\isacharparenright}{\kern0pt}\ {\isacharparenleft}{\kern0pt}\isactrlbold n\isavar{k}{\isacharparenright}{\kern0pt}\ \isavar{k}}%
}%
\SNIP{Hybrids-Paper-Statements:thm:rko-num-inv-0}{%
\isakeywordONE{thm}\isamarkupfalse%
\ rko{\isacharunderscore}{\kern0pt}num{\isacharunderscore}{\kern0pt}inv%
\isanewline%
}%
\SNIP{Hybrids-Paper-Statements:thm:rko-num-inv-1}{%
\isa{\isaconst{rko}\ \isavar{L}\ \isavar{Kp}\ \isavar{s}\ {\isacharparenleft}{\kern0pt}\isactrlbold n\isavar{k}{\isacharparenright}{\kern0pt}\ \isavar{r}\ {\isasymLongrightarrow}\ \isavar{r}\ {\isacharequal}{\kern0pt}\ \isavar{k}}%
}%
\SNIP{Hybrids-Paper-Statements:thm:rko-orF-0}{%
\isakeywordONE{thm}\isamarkupfalse%
\ rko{\isacharunderscore}{\kern0pt}orF%
\isanewline%
}%
\SNIP{Hybrids-Paper-Statements:thm:rko-orF-1}{%
\isa{{\isasymlbrakk}\isaconst{rko}\ \isavar{L}\ \isavar{Kp}\ \isavar{s}\ \isavar{a}\ {\isasymlbrace}\isaconst{False}{\isasymrbrace}{\isacharsemicolon}{\kern0pt}\ \isaconst{rko}\ \isavar{L}\ \isavar{Kp}\ \isavar{s}\ \isavar{b}\ {\isasymlbrace}\isaconst{False}{\isasymrbrace}{\isasymrbrakk}\ {\isasymLongrightarrow}\ \isaconst{rko}\ \isavar{L}\ \isavar{Kp}\ {\isacharparenleft}{\kern0pt}\isaconst{Suc}\ \isavar{s}{\isacharparenright}{\kern0pt}\ {\isacharparenleft}{\kern0pt}\isavar{a}\ \isactrlbold {\isasymor}\ \isavar{b}{\isacharparenright}{\kern0pt}\ {\isasymlbrace}\isaconst{False}{\isasymrbrace}}%
}%
\SNIP{Hybrids-Paper-Statements:thm:rko-or-inv-0}{%
\isakeywordONE{thm}\isamarkupfalse%
\ rko{\isacharunderscore}{\kern0pt}or{\isacharunderscore}{\kern0pt}inv%
\isanewline%
}%
\SNIP{Hybrids-Paper-Statements:thm:rko-or-inv-1}{%
\isa{\isaconst{rko}\ \isavar{L}\ \isavar{Kp}\ \isavar{s}\ {\isacharparenleft}{\kern0pt}\isavar{a}\ \isactrlbold {\isasymor}\ \isavar{b}{\isacharparenright}{\kern0pt}\ \isavar{r}\ {\isasymLongrightarrow}\ {\isasymexists}\isabound{s{\isacharprime}{\kern0pt}}{\isachardot}{\kern0pt}\ \isavar{s}\ {\isacharequal}{\kern0pt}\ \isaconst{Suc}\ \isabound{s{\isacharprime}{\kern0pt}}\ {\isasymand}\ {\isacharparenleft}{\kern0pt}\isaconst{rko}\ \isavar{L}\ \isavar{Kp}\ \isabound{s{\isacharprime}{\kern0pt}}\ \isavar{a}\ {\isasymlbrace}\isaconst{True}{\isasymrbrace}\ {\isasymand}\ \isavar{r}\ {\isacharequal}{\kern0pt}\ {\isasymlbrace}\isaconst{True}{\isasymrbrace}\ {\isasymor}\ \isaconst{rko}\ \isavar{L}\ \isavar{Kp}\ \isabound{s{\isacharprime}{\kern0pt}}\ \isavar{b}\ {\isasymlbrace}\isaconst{True}{\isasymrbrace}\ {\isasymand}\ \isavar{r}\ {\isacharequal}{\kern0pt}\ {\isasymlbrace}\isaconst{True}{\isasymrbrace}\ {\isasymor}\ \isaconst{rko}\ \isavar{L}\ \isavar{Kp}\ \isabound{s{\isacharprime}{\kern0pt}}\ \isavar{a}\ {\isasymlbrace}\isaconst{False}{\isasymrbrace}\ {\isasymand}\ \isaconst{rko}\ \isavar{L}\ \isavar{Kp}\ \isabound{s{\isacharprime}{\kern0pt}}\ \isavar{b}\ {\isasymlbrace}\isaconst{False}{\isasymrbrace}\ {\isasymand}\ \isavar{r}\ {\isacharequal}{\kern0pt}\ {\isasymlbrace}\isaconst{False}{\isasymrbrace}{\isacharparenright}{\kern0pt}}%
}%
\SNIP{Hybrids-Paper-Statements:thm:rko-riT-0}{%
\isakeywordONE{thm}\isamarkupfalse%
\ rko{\isacharunderscore}{\kern0pt}riT%
\isanewline%
}%
\SNIP{Hybrids-Paper-Statements:thm:rko-riT-1}{%
\isa{{\isasymlbrakk}\isaconst{rkh}\ \isavar{L}\ \isavar{Kp}\ \isavar{s}\ \isavar{t}\ {\isacharparenleft}{\kern0pt}\isaconst{rkhI}\ \isavar{k}\ \isavar{ts}{\isacharparenright}{\kern0pt}{\isacharsemicolon}{\kern0pt}\ \isaconst{length}\ \isavar{ts}\ {\isacharequal}{\kern0pt}\ \isafree{ar}\ \isavar{k}{\isacharsemicolon}{\kern0pt}\ \isaconst{length}\ \isavar{ns}\ {\isacharequal}{\kern0pt}\ \isafree{ar}\ \isavar{k}{\isacharsemicolon}{\kern0pt}\ {\isasymforall}\isabound{i}{\isacharless}{\kern0pt}\isafree{ar}\ \isavar{k}{\isachardot}{\kern0pt}\ \isaconst{rko}\ \isavar{L}\ \isavar{Kp}\ \isavar{s}\ {\isacharparenleft}{\kern0pt}\isavar{ts}\ {\isacharbang}{\kern0pt}\ \isabound{i}{\isacharparenright}{\kern0pt}\ {\isacharparenleft}{\kern0pt}\isavar{ns}\ {\isacharbang}{\kern0pt}\ \isabound{i}{\isacharparenright}{\kern0pt}{\isacharsemicolon}{\kern0pt}\ {\isasymlbrace}\isavar{P}{\isasymrbrace}\ {\isasymle}\ \isavar{s}{\isacharsemicolon}{\kern0pt}\ \isavar{P}\ {\isasymP}{\isasymlbrakk}{\isacharbraceleft}{\kern0pt}{\isacharbar}{\kern0pt}\isafree{ante}\ \isavar{k}\ {\isacharparenleft}{\kern0pt}\isaconst{map}\ \isaconst{trm{\isacharunderscore}{\kern0pt}num}\ \isavar{ns}{\isacharparenright}{\kern0pt}{\isacharbar}{\kern0pt}{\isacharbraceright}{\kern0pt}\ {\isasymturnstile}\ \isavar{b}{\isasymrbrakk}{\isacharsemicolon}{\kern0pt}\ \isavar{L}\ {\isacharparenleft}{\kern0pt}\isafree{lv}\ \isavar{k}{\isacharparenright}{\kern0pt}\ {\isacharparenleft}{\kern0pt}\isafree{ante}\ \isavar{k}\ {\isacharparenleft}{\kern0pt}\isaconst{map}\ \isaconst{trm{\isacharunderscore}{\kern0pt}num}\ \isavar{ns}{\isacharparenright}{\kern0pt}{\isacharparenright}{\kern0pt}\ {\isasymlongrightarrow}\ {\isacharparenleft}{\kern0pt}{\isasymexists}\isabound{s{\isacharprime}{\kern0pt}}{\isachardot}{\kern0pt}\ \isaconst{rko}\ \isavar{L}\ \isavar{Kp}\ \isabound{s{\isacharprime}{\kern0pt}}\ \isavar{b}\ {\isasymlbrace}\isaconst{True}{\isasymrbrace}{\isacharparenright}{\kern0pt}{\isasymrbrakk}\ {\isasymLongrightarrow}\ \isaconst{rko}\ \isavar{L}\ \isavar{Kp}\ {\isacharparenleft}{\kern0pt}\isaconst{Suc}\ \isavar{s}{\isacharparenright}{\kern0pt}\ {\isacharparenleft}{\kern0pt}\isavar{t}\ \isactrlbold {\isasymcdot}\ \isavar{b}{\isacharparenright}{\kern0pt}\ {\isasymlbrace}\isaconst{True}{\isasymrbrace}}%
}%
\SNIP{Hybrids-Paper-Statements:thm:rko-subf-stable-0}{%
\isakeywordONE{thm}\isamarkupfalse%
\ rko{\isacharunderscore}{\kern0pt}subf{\isacharunderscore}{\kern0pt}stable%
\isanewline%
}%
\SNIP{Hybrids-Paper-Statements:thm:rko-subf-stable-1}{%
\isa{{\isasymlbrakk}\isaconst{rko}\ \isavar{L}\ \isavar{Kp}\ \isavar{s}\ \isavar{t}\ \isavar{r}{\isacharsemicolon}{\kern0pt}\ \isaconst{sri{\isacharunderscore}{\kern0pt}ws}\ \isavar{{\isasymsigma}}{\isasymrbrakk}\ {\isasymLongrightarrow}\ {\isasymexists}\isabound{s{\isadigit{2}}}{\isachardot}{\kern0pt}\ \isaconst{rko}\ \isavar{L}\ \isavar{Kp}\ \isabound{s{\isadigit{2}}}\ {\isacharparenleft}{\kern0pt}\isavar{{\isasymsigma}}\ {\isasymdownharpoonleft}\ \isavar{t}{\isacharparenright}{\kern0pt}\ \isavar{r}}%
}%
\SNIP{Hybrids-Paper-Statements:thm:rko-suc-inv-0}{%
\isakeywordONE{thm}\isamarkupfalse%
\ rko{\isacharunderscore}{\kern0pt}suc{\isacharunderscore}{\kern0pt}inv%
\isanewline%
}%
\SNIP{Hybrids-Paper-Statements:thm:rko-suc-inv-1}{%
\isa{\isaconst{rko}\ \isavar{L}\ \isavar{Kp}\ \isavar{s}\ {\isacharparenleft}{\kern0pt}\isactrlbold S\ \isavar{a}{\isacharparenright}{\kern0pt}\ \isavar{r}\ {\isasymLongrightarrow}\ {\isasymexists}\isabound{s{\isacharprime}{\kern0pt}}\ \isabound{ra}{\isachardot}{\kern0pt}\ \isavar{s}\ {\isacharequal}{\kern0pt}\ \isaconst{Suc}\ \isabound{s{\isacharprime}{\kern0pt}}\ {\isasymand}\ \isavar{r}\ {\isacharequal}{\kern0pt}\ \isaconst{Suc}\ \isabound{ra}\ {\isasymand}\ \isaconst{rko}\ \isavar{L}\ \isavar{Kp}\ \isabound{s{\isacharprime}{\kern0pt}}\ \isavar{a}\ \isabound{ra}}%
}%
\SNIP{Hybrids-Paper-Statements:thm:rko-unique-excl-0}{%
\isakeywordONE{thm}\isamarkupfalse%
\ rko{\isacharunderscore}{\kern0pt}unique{\isacharunderscore}{\kern0pt}excl%
\isanewline%
}%
\SNIP{Hybrids-Paper-Statements:thm:rko-unique-excl-1}{%
\isa{\isaconst{rko}\ \isavar{L}\ \isavar{Kp}\ \isavar{s}\ \isavar{t}\ \isavar{r}\ {\isasymLongrightarrow}\ {\isacharparenleft}{\kern0pt}{\isasymforall}\isabound{s{\isacharprime}{\kern0pt}}\ \isabound{r{\isacharprime}{\kern0pt}}{\isachardot}{\kern0pt}\ \isaconst{rko}\ \isavar{L}\ \isavar{Kp}\ \isabound{s{\isacharprime}{\kern0pt}}\ \isavar{t}\ \isabound{r{\isacharprime}{\kern0pt}}\ {\isasymlongrightarrow}\ \isabound{r{\isacharprime}{\kern0pt}}\ {\isacharequal}{\kern0pt}\ \isavar{r}{\isacharparenright}{\kern0pt}\ {\isasymand}\ {\isacharparenleft}{\kern0pt}{\isasymforall}\isabound{s{\isacharprime}{\kern0pt}}\ \isabound{w}{\isachardot}{\kern0pt}\ {\isasymnot}\ \isaconst{rkh}\ \isavar{L}\ \isavar{Kp}\ \isabound{s{\isacharprime}{\kern0pt}}\ \isavar{t}\ \isabound{w}{\isacharparenright}{\kern0pt}}%
}%
\SNIP{Hybrids-Paper-Statements:thm:rkx-0-0}{%
\isakeywordONE{thm}\isamarkupfalse%
\ rkx{\isacharunderscore}{\kern0pt}{\isadigit{0}}%
\isanewline%
}%
\SNIP{Hybrids-Paper-Statements:thm:rkx-0-1}{%
\isa{\isaconst{sri{\isacharunderscore}{\kern0pt}dx}\ \isavar{P}\ \isavar{{\isasymGamma}}\ {\isacharparenleft}{\kern0pt}\isactrlbold {\isadigit{0}}\ \isactrlbold N{\isacharparenright}{\kern0pt}}%
}%
\SNIP{Hybrids-Paper-Statements:thm:rkx-R-suc-0}{%
\isakeywordONE{thm}\isamarkupfalse%
\ rkx{\isacharunderscore}{\kern0pt}R{\isacharunderscore}{\kern0pt}suc%
\isanewline%
}%
\SNIP{Hybrids-Paper-Statements:thm:rkx-R-suc-1}{%
\isa{{\isasymlbrakk}\isavar{P}\ {\isasymC}{\isasymlbrakk}\isavar{{\isasymGamma}}\ {\isasymturnstile}\ \isavar{m}\ \isactrlbold N{\isasymrbrakk}{\isacharsemicolon}{\kern0pt}\ \isavar{P}\ {\isasymC}{\isasymlbrakk}\isavar{{\isasymGamma}}\ {\isasymturnstile}\ \isavar{h}\ \isactrlbold {\isasymcdot}\ \isavar{m}\ \isactrlbold {\isasymcdot}\ {\isacharparenleft}{\kern0pt}\isactrlbold R\ \isactrlbold {\isasymcdot}\ \isavar{g}\ \isactrlbold {\isasymcdot}\ \isavar{h}\ \isactrlbold {\isasymcdot}\ \isavar{m}{\isacharparenright}{\kern0pt}\ \isactrlbold N{\isasymrbrakk}{\isacharsemicolon}{\kern0pt}\ \isaconst{wftx}\ \isafree{E}\ \isavar{g}{\isasymrbrakk}\ {\isasymLongrightarrow}\ \isaconst{sri{\isacharunderscore}{\kern0pt}dx}\ \isavar{P}\ \isavar{{\isasymGamma}}\ {\isacharparenleft}{\kern0pt}\isactrlbold R\ \isactrlbold {\isasymcdot}\ \isavar{g}\ \isactrlbold {\isasymcdot}\ \isavar{h}\ \isactrlbold {\isasymcdot}\ {\isacharparenleft}{\kern0pt}\isactrlbold S\ \isavar{m}{\isacharparenright}{\kern0pt}\ \isactrlbold {\isacharequal}{\kern0pt}\ \isavar{h}\ \isactrlbold {\isasymcdot}\ \isavar{m}\ \isactrlbold {\isasymcdot}\ {\isacharparenleft}{\kern0pt}\isactrlbold R\ \isactrlbold {\isasymcdot}\ \isavar{g}\ \isactrlbold {\isasymcdot}\ \isavar{h}\ \isactrlbold {\isasymcdot}\ \isavar{m}{\isacharparenright}{\kern0pt}{\isacharparenright}{\kern0pt}}%
}%
\SNIP{Hybrids-Paper-Statements:thm:rkx-allE-0}{%
\isakeywordONE{thm}\isamarkupfalse%
\ rkx{\isacharunderscore}{\kern0pt}allE%
\isanewline%
}%
\SNIP{Hybrids-Paper-Statements:thm:rkx-allE-1}{%
\isa{{\isasymlbrakk}\isavar{P}\ {\isasymC}{\isasymlbrakk}\isavar{{\isasymGamma}}\ {\isasymturnstile}\ \isactrlbold A\ \isactrlbold {\isasymcdot}\ \isavar{f}{\isasymrbrakk}{\isacharsemicolon}{\kern0pt}\ \isavar{P}\ {\isasymC}{\isasymlbrakk}\isavar{{\isasymGamma}}\ {\isasymturnstile}\ \isavar{a}\ \isactrlbold N{\isasymrbrakk}{\isasymrbrakk}\ {\isasymLongrightarrow}\ \isaconst{sri{\isacharunderscore}{\kern0pt}dx}\ \isavar{P}\ \isavar{{\isasymGamma}}\ {\isacharparenleft}{\kern0pt}\isavar{f}\ \isactrlbold {\isasymcdot}\ \isavar{a}{\isacharparenright}{\kern0pt}}%
}%
\SNIP{Hybrids-Paper-Statements:thm:rkx-allI-0}{%
\isakeywordONE{thm}\isamarkupfalse%
\ rkx{\isacharunderscore}{\kern0pt}allI%
\isanewline%
}%
\SNIP{Hybrids-Paper-Statements:thm:rkx-allI-1}{%
\isa{\isavar{P}\ {\isasymC}{\isasymlbrakk}\isactrlbold v\isactrlsub {\isadigit{0}}\ \isactrlbold N\ {\isasymtriangleright}\ {\isasymupharpoonleft}\isavar{{\isasymGamma}}\ {\isasymturnstile}\ {\isacharparenleft}{\kern0pt}{\isasymupharpoonleft}\isavar{f}{\isacharparenright}{\kern0pt}\ \isactrlbold {\isasymcdot}\ \isactrlbold v\isactrlsub {\isadigit{0}}{\isasymrbrakk}\ {\isasymLongrightarrow}\ \isaconst{sri{\isacharunderscore}{\kern0pt}dx}\ \isavar{P}\ \isavar{{\isasymGamma}}\ {\isacharparenleft}{\kern0pt}\isactrlbold A\ \isactrlbold {\isasymcdot}\ \isavar{f}{\isacharparenright}{\kern0pt}}%
}%
\SNIP{Hybrids-Paper-Statements:thm:rkx-bot-TE-0}{%
\isakeywordONE{thm}\isamarkupfalse%
\ rkx{\isacharunderscore}{\kern0pt}bot{\isacharunderscore}{\kern0pt}TE%
\isanewline%
}%
\SNIP{Hybrids-Paper-Statements:thm:rkx-bot-TE-1}{%
\isa{{\isasymlbrakk}\isavar{P}\ {\isasymC}{\isasymlbrakk}\isavar{{\isasymGamma}}\ {\isasymturnstile}\ \isactrlbold {\isasymbottom}\ \isactrlbold N{\isasymrbrakk}{\isacharsemicolon}{\kern0pt}\ \isaconst{wftx}\ \isafree{E}\ \isavar{p}{\isasymrbrakk}\ {\isasymLongrightarrow}\ \isaconst{sri{\isacharunderscore}{\kern0pt}dx}\ \isavar{P}\ \isavar{{\isasymGamma}}\ \isavar{p}}%
}%
\SNIP{Hybrids-Paper-Statements:thm:rkx-conv-0}{%
\isakeywordONE{thm}\isamarkupfalse%
\ rkx{\isacharunderscore}{\kern0pt}conv%
\isanewline%
}%
\SNIP{Hybrids-Paper-Statements:thm:rkx-conv-1}{%
\isa{{\isasymlbrakk}\isavar{P}\ {\isasymC}{\isasymlbrakk}\isavar{{\isasymGamma}}\ {\isasymturnstile}\ \isavar{c{\isacharprime}{\kern0pt}}{\isasymrbrakk}{\isacharsemicolon}{\kern0pt}\ \isaconst{hstepx}\ \isafree{E}\ \isavar{c}\ \isavar{c{\isacharprime}{\kern0pt}}{\isasymrbrakk}\ {\isasymLongrightarrow}\ \isaconst{sri{\isacharunderscore}{\kern0pt}dx}\ \isavar{P}\ \isavar{{\isasymGamma}}\ \isavar{c}}%
}%
\SNIP{Hybrids-Paper-Statements:thm:rkx-convE-0}{%
\isakeywordONE{thm}\isamarkupfalse%
\ rkx{\isacharunderscore}{\kern0pt}convE%
\isanewline%
}%
\SNIP{Hybrids-Paper-Statements:thm:rkx-convE-1}{%
\isa{{\isasymlbrakk}\isavar{P}\ {\isasymC}{\isasymlbrakk}\isavar{{\isasymGamma}}\ {\isasymturnstile}\ \isavar{c}{\isasymrbrakk}{\isacharsemicolon}{\kern0pt}\ \isaconst{hstepx}\ \isafree{E}\ \isavar{c}\ \isavar{c{\isacharprime}{\kern0pt}}{\isasymrbrakk}\ {\isasymLongrightarrow}\ \isaconst{sri{\isacharunderscore}{\kern0pt}dx}\ \isavar{P}\ \isavar{{\isasymGamma}}\ \isavar{c{\isacharprime}{\kern0pt}}}%
}%
\SNIP{Hybrids-Paper-Statements:thm:rkx-conv-eq-0}{%
\isakeywordONE{thm}\isamarkupfalse%
\ rkx{\isacharunderscore}{\kern0pt}conv{\isacharunderscore}{\kern0pt}eq%
\isanewline%
}%
\SNIP{Hybrids-Paper-Statements:thm:rkx-conv-eq-1}{%
\isa{{\isasymlbrakk}\isavar{P}\ {\isasymC}{\isasymlbrakk}\isavar{{\isasymGamma}}\ {\isasymturnstile}\ \isavar{c{\isacharprime}{\kern0pt}}\ \isactrlbold N{\isasymrbrakk}{\isacharsemicolon}{\kern0pt}\ \isaconst{hstepx}\ \isafree{E}\ \isavar{c}\ \isavar{c{\isacharprime}{\kern0pt}}{\isasymrbrakk}\ {\isasymLongrightarrow}\ \isaconst{sri{\isacharunderscore}{\kern0pt}dx}\ \isavar{P}\ \isavar{{\isasymGamma}}\ {\isacharparenleft}{\kern0pt}\isavar{c}\ \isactrlbold {\isacharequal}{\kern0pt}\ \isavar{c{\isacharprime}{\kern0pt}}{\isacharparenright}{\kern0pt}}%
}%
\SNIP{Hybrids-Paper-Statements:thm:rkx-conv-negE-0}{%
\isakeywordONE{thm}\isamarkupfalse%
\ rkx{\isacharunderscore}{\kern0pt}conv{\isacharunderscore}{\kern0pt}negE%
\isanewline%
}%
\SNIP{Hybrids-Paper-Statements:thm:rkx-conv-negE-1}{%
\isa{{\isasymlbrakk}\isavar{P}\ {\isasymC}{\isasymlbrakk}\isavar{{\isasymGamma}}\ {\isasymturnstile}\ \isactrlbold {\isasymnot}\isavar{c}{\isasymrbrakk}{\isacharsemicolon}{\kern0pt}\ \isaconst{hstepx}\ \isafree{E}\ \isavar{c}\ \isavar{c{\isacharprime}{\kern0pt}}{\isasymrbrakk}\ {\isasymLongrightarrow}\ \isaconst{sri{\isacharunderscore}{\kern0pt}dx}\ \isavar{P}\ \isavar{{\isasymGamma}}\ {\isacharparenleft}{\kern0pt}\isactrlbold {\isasymnot}\isavar{c{\isacharprime}{\kern0pt}}{\isacharparenright}{\kern0pt}}%
}%
\SNIP{Hybrids-Paper-Statements:thm:rkx-cut-0}{%
\isakeywordONE{thm}\isamarkupfalse%
\ rkx{\isacharunderscore}{\kern0pt}cut%
\isanewline%
}%
\SNIP{Hybrids-Paper-Statements:thm:rkx-cut-1}{%
\isa{{\isasymlbrakk}\isavar{P}\ {\isasymC}{\isasymlbrakk}\isavar{{\isasymGamma}}\ {\isasymturnstile}\ \isavar{a}{\isasymrbrakk}{\isacharsemicolon}{\kern0pt}\ \isavar{P}\ {\isasymC}{\isasymlbrakk}\isavar{a}\ {\isasymtriangleright}\ \isavar{{\isasymGamma}}\ {\isasymturnstile}\ \isavar{c}{\isasymrbrakk}{\isasymrbrakk}\ {\isasymLongrightarrow}\ \isaconst{sri{\isacharunderscore}{\kern0pt}dx}\ \isavar{P}\ \isavar{{\isasymGamma}}\ \isavar{c}}%
}%
\SNIP{Hybrids-Paper-Statements:thm:rkx-disjE3-0}{%
\isakeywordONE{thm}\isamarkupfalse%
\ rkx{\isacharunderscore}{\kern0pt}disjE{\isadigit{3}}%
\isanewline%
}%
\SNIP{Hybrids-Paper-Statements:thm:rkx-disjE3-1}{%
\isa{\isavar{P}\ {\isasymC}{\isasymlbrakk}\isavar{{\isasymGamma}}\ {\isasymturnstile}\ \isactrlbold {\isasymnot}{\isacharparenleft}{\kern0pt}\isavar{a}\ \isactrlbold {\isasymor}\ \isavar{b}{\isacharparenright}{\kern0pt}{\isasymrbrakk}\ {\isasymLongrightarrow}\ \isaconst{sri{\isacharunderscore}{\kern0pt}dx}\ \isavar{P}\ \isavar{{\isasymGamma}}\ {\isacharparenleft}{\kern0pt}\isactrlbold {\isasymnot}\isavar{b}{\isacharparenright}{\kern0pt}}%
}%
\SNIP{Hybrids-Paper-Statements:thm:rkx-disjI1-0}{%
\isakeywordONE{thm}\isamarkupfalse%
\ rkx{\isacharunderscore}{\kern0pt}disjI{\isadigit{1}}%
\isanewline%
}%
\SNIP{Hybrids-Paper-Statements:thm:rkx-disjI1-1}{%
\isa{{\isasymlbrakk}\isavar{P}\ {\isasymC}{\isasymlbrakk}\isavar{{\isasymGamma}}\ {\isasymturnstile}\ \isavar{a}{\isasymrbrakk}{\isacharsemicolon}{\kern0pt}\ \isaconst{wftx}\ \isafree{E}\ \isavar{b}{\isasymrbrakk}\ {\isasymLongrightarrow}\ \isaconst{sri{\isacharunderscore}{\kern0pt}dx}\ \isavar{P}\ \isavar{{\isasymGamma}}\ {\isacharparenleft}{\kern0pt}\isavar{a}\ \isactrlbold {\isasymor}\ \isavar{b}{\isacharparenright}{\kern0pt}}%
}%
\SNIP{Hybrids-Paper-Statements:thm:rkx-dnegE-0}{%
\isakeywordONE{thm}\isamarkupfalse%
\ rkx{\isacharunderscore}{\kern0pt}dnegE%
\isanewline%
}%
\SNIP{Hybrids-Paper-Statements:thm:rkx-dnegE-1}{%
\isa{\isavar{P}\ {\isasymC}{\isasymlbrakk}\isavar{{\isasymGamma}}\ {\isasymturnstile}\ \isactrlbold {\isasymnot}\isactrlbold {\isasymnot}\isavar{a}{\isasymrbrakk}\ {\isasymLongrightarrow}\ \isaconst{sri{\isacharunderscore}{\kern0pt}dx}\ \isavar{P}\ \isavar{{\isasymGamma}}\ \isavar{a}}%
}%
\SNIP{Hybrids-Paper-Statements:thm:rkx-dnegI-0}{%
\isakeywordONE{thm}\isamarkupfalse%
\ rkx{\isacharunderscore}{\kern0pt}dnegI%
\isanewline%
}%
\SNIP{Hybrids-Paper-Statements:thm:rkx-dnegI-1}{%
\isa{\isavar{P}\ {\isasymC}{\isasymlbrakk}\isavar{{\isasymGamma}}\ {\isasymturnstile}\ \isavar{a}{\isasymrbrakk}\ {\isasymLongrightarrow}\ \isaconst{sri{\isacharunderscore}{\kern0pt}dx}\ \isavar{P}\ \isavar{{\isasymGamma}}\ {\isacharparenleft}{\kern0pt}\isactrlbold {\isasymnot}\isactrlbold {\isasymnot}\isavar{a}{\isacharparenright}{\kern0pt}}%
}%
\SNIP{Hybrids-Paper-Statements:thm:rkx-eqTE-0}{%
\isakeywordONE{thm}\isamarkupfalse%
\ rkx{\isacharunderscore}{\kern0pt}eqTE%
\isanewline%
}%
\SNIP{Hybrids-Paper-Statements:thm:rkx-eqTE-1}{%
\isa{\isavar{P}\ {\isasymC}{\isasymlbrakk}\isavar{{\isasymGamma}}\ {\isasymturnstile}\ \isavar{a}\ \isactrlbold {\isacharequal}{\kern0pt}\ \isavar{b}\ \isactrlbold B{\isasymrbrakk}\ {\isasymLongrightarrow}\ \isaconst{sri{\isacharunderscore}{\kern0pt}dx}\ \isavar{P}\ \isavar{{\isasymGamma}}\ {\isacharparenleft}{\kern0pt}{\isacharparenleft}{\kern0pt}\isavar{a}\ \isactrlbold N{\isacharparenright}{\kern0pt}\ \isactrlbold {\isasymand}\ {\isacharparenleft}{\kern0pt}\isavar{b}\ \isactrlbold N{\isacharparenright}{\kern0pt}{\isacharparenright}{\kern0pt}}%
}%
\SNIP{Hybrids-Paper-Statements:thm:rkx-eqTI-0}{%
\isakeywordONE{thm}\isamarkupfalse%
\ rkx{\isacharunderscore}{\kern0pt}eqTI%
\isanewline%
}%
\SNIP{Hybrids-Paper-Statements:thm:rkx-eqTI-1}{%
\isa{{\isasymlbrakk}\isavar{P}\ {\isasymC}{\isasymlbrakk}\isavar{{\isasymGamma}}\ {\isasymturnstile}\ \isavar{a}\ \isactrlbold N{\isasymrbrakk}{\isacharsemicolon}{\kern0pt}\ \isavar{P}\ {\isasymC}{\isasymlbrakk}\isavar{{\isasymGamma}}\ {\isasymturnstile}\ \isavar{b}\ \isactrlbold N{\isasymrbrakk}{\isasymrbrakk}\ {\isasymLongrightarrow}\ \isaconst{sri{\isacharunderscore}{\kern0pt}dx}\ \isavar{P}\ \isavar{{\isasymGamma}}\ {\isacharparenleft}{\kern0pt}\isavar{a}\ \isactrlbold {\isacharequal}{\kern0pt}\ \isavar{b}\ \isactrlbold B{\isacharparenright}{\kern0pt}}%
}%
\SNIP{Hybrids-Paper-Statements:thm:rkx-eq-refl1-0}{%
\isakeywordONE{thm}\isamarkupfalse%
\ rkx{\isacharunderscore}{\kern0pt}eq{\isacharunderscore}{\kern0pt}refl{\isadigit{1}}%
\isanewline%
}%
\SNIP{Hybrids-Paper-Statements:thm:rkx-eq-refl1-1}{%
\isa{\isavar{P}\ {\isasymC}{\isasymlbrakk}\isavar{{\isasymGamma}}\ {\isasymturnstile}\ \isavar{a}\ \isactrlbold N{\isasymrbrakk}\ {\isasymLongrightarrow}\ \isaconst{sri{\isacharunderscore}{\kern0pt}dx}\ \isavar{P}\ \isavar{{\isasymGamma}}\ {\isacharparenleft}{\kern0pt}\isavar{a}\ \isactrlbold {\isacharequal}{\kern0pt}\ \isavar{a}{\isacharparenright}{\kern0pt}}%
}%
\SNIP{Hybrids-Paper-Statements:thm:rkx-eq-refl2-0}{%
\isakeywordONE{thm}\isamarkupfalse%
\ rkx{\isacharunderscore}{\kern0pt}eq{\isacharunderscore}{\kern0pt}refl{\isadigit{2}}%
\isanewline%
}%
\SNIP{Hybrids-Paper-Statements:thm:rkx-eq-refl2-1}{%
\isa{\isavar{P}\ {\isasymC}{\isasymlbrakk}\isavar{{\isasymGamma}}\ {\isasymturnstile}\ \isavar{a}\ \isactrlbold {\isacharequal}{\kern0pt}\ \isavar{a}{\isasymrbrakk}\ {\isasymLongrightarrow}\ \isaconst{sri{\isacharunderscore}{\kern0pt}dx}\ \isavar{P}\ \isavar{{\isasymGamma}}\ {\isacharparenleft}{\kern0pt}\isavar{a}\ \isactrlbold N{\isacharparenright}{\kern0pt}}%
}%
\SNIP{Hybrids-Paper-Statements:thm:rkx-eq-subs-0}{%
\isakeywordONE{thm}\isamarkupfalse%
\ rkx{\isacharunderscore}{\kern0pt}eq{\isacharunderscore}{\kern0pt}subs%
\isanewline%
}%
\SNIP{Hybrids-Paper-Statements:thm:rkx-eq-subs-1}{%
\isa{{\isasymlbrakk}\isavar{P}\ {\isasymC}{\isasymlbrakk}\isavar{{\isasymGamma}}\ {\isasymturnstile}\ \isavar{a}\ \isactrlbold {\isacharequal}{\kern0pt}\ \isavar{b}{\isasymrbrakk}{\isacharsemicolon}{\kern0pt}\ \isavar{P}\ {\isasymC}{\isasymlbrakk}\isavar{{\isasymGamma}}\ {\isasymturnstile}\ {\isacharbrackleft}{\kern0pt}\isavar{i}{\isasymZpinj}\isavar{a}{\isacharbrackright}{\kern0pt}\isavar{p}{\isasymrbrakk}{\isacharsemicolon}{\kern0pt}\ \isaconst{wftx}\ \isafree{E}\ \isavar{p}{\isasymrbrakk}\ {\isasymLongrightarrow}\ \isaconst{sri{\isacharunderscore}{\kern0pt}dx}\ \isavar{P}\ \isavar{{\isasymGamma}}\ {\isacharparenleft}{\kern0pt}{\isacharbrackleft}{\kern0pt}\isavar{i}{\isasymZpinj}\isavar{b}{\isacharbrackright}{\kern0pt}\isavar{p}{\isacharparenright}{\kern0pt}}%
}%
\SNIP{Hybrids-Paper-Statements:thm:rkx-eq-sym-0}{%
\isakeywordONE{thm}\isamarkupfalse%
\ rkx{\isacharunderscore}{\kern0pt}eq{\isacharunderscore}{\kern0pt}sym%
\isanewline%
}%
\SNIP{Hybrids-Paper-Statements:thm:rkx-eq-sym-1}{%
\isa{\isavar{P}\ {\isasymC}{\isasymlbrakk}\isavar{{\isasymGamma}}\ {\isasymturnstile}\ \isavar{a}\ \isactrlbold {\isacharequal}{\kern0pt}\ \isavar{b}{\isasymrbrakk}\ {\isasymLongrightarrow}\ \isaconst{sri{\isacharunderscore}{\kern0pt}dx}\ \isavar{P}\ \isavar{{\isasymGamma}}\ {\isacharparenleft}{\kern0pt}\isavar{b}\ \isactrlbold {\isacharequal}{\kern0pt}\ \isavar{a}{\isacharparenright}{\kern0pt}}%
}%
\SNIP{Hybrids-Paper-Statements:thm:rkx-false-eqE-0}{%
\isakeywordONE{thm}\isamarkupfalse%
\ rkx{\isacharunderscore}{\kern0pt}false{\isacharunderscore}{\kern0pt}eqE%
\isanewline%
}%
\SNIP{Hybrids-Paper-Statements:thm:rkx-false-eqE-1}{%
\isa{\isavar{P}\ {\isasymC}{\isasymlbrakk}\isavar{{\isasymGamma}}\ {\isasymturnstile}\ \isavar{a}\ \isactrlbold {\isacharequal}{\kern0pt}\ \isactrlbold n{\isadigit{0}}{\isasymrbrakk}\ {\isasymLongrightarrow}\ \isaconst{sri{\isacharunderscore}{\kern0pt}dx}\ \isavar{P}\ \isavar{{\isasymGamma}}\ {\isacharparenleft}{\kern0pt}\isactrlbold {\isasymnot}\isavar{a}{\isacharparenright}{\kern0pt}}%
}%
\SNIP{Hybrids-Paper-Statements:thm:rkx-hyp-0}{%
\isakeywordONE{thm}\isamarkupfalse%
\ rkx{\isacharunderscore}{\kern0pt}hyp%
\isanewline%
}%
\SNIP{Hybrids-Paper-Statements:thm:rkx-hyp-1}{%
\isa{\isaconst{wftx}\ \isafree{E}\ \isavar{c}\ {\isasymLongrightarrow}\ \isaconst{sri{\isacharunderscore}{\kern0pt}dx}\ \isavar{P}\ {\isacharparenleft}{\kern0pt}\isavar{c}\ {\isasymtriangleright}\ \isavar{{\isasymGamma}}{\isacharparenright}{\kern0pt}\ \isavar{c}}%
}%
\SNIP{Hybrids-Paper-Statements:thm:rkx-nat-ind-0}{%
\isakeywordONE{thm}\isamarkupfalse%
\ rkx{\isacharunderscore}{\kern0pt}nat{\isacharunderscore}{\kern0pt}ind%
\isanewline%
}%
\SNIP{Hybrids-Paper-Statements:thm:rkx-nat-ind-1}{%
\isa{{\isasymlbrakk}\isavar{P}\ {\isasymC}{\isasymlbrakk}\isavar{{\isasymGamma}}\ {\isasymturnstile}\ {\isacharbrackleft}{\kern0pt}\isavar{i}{\isasymZpinj}\isactrlbold {\isadigit{0}}{\isacharbrackright}{\kern0pt}\isavar{c}{\isasymrbrakk}{\isacharsemicolon}{\kern0pt}\ \isavar{P}\ {\isasymC}{\isasymlbrakk}\isaconst{trmVar}\ \isavar{i}\ \isactrlbold N\ {\isasymtriangleright}\ \isavar{c}\ {\isasymtriangleright}\ \isavar{{\isasymGamma}}\ {\isasymturnstile}\ {\isacharbrackleft}{\kern0pt}\isavar{i}{\isasymZpinj}\isactrlbold S\ \isaconst{trmVar}\ \isavar{i}{\isacharbrackright}{\kern0pt}\isavar{c}{\isasymrbrakk}{\isacharsemicolon}{\kern0pt}\ \isavar{P}\ {\isasymC}{\isasymlbrakk}\isavar{{\isasymGamma}}\ {\isasymturnstile}\ \isavar{a}\ \isactrlbold N{\isasymrbrakk}{\isacharsemicolon}{\kern0pt}\ \isaconst{wftx}\ \isafree{E}\ \isavar{c}{\isacharsemicolon}{\kern0pt}\ {\isasymnot}\ \isaconst{free}\ \isavar{i}\ \isavar{{\isasymGamma}}{\isasymrbrakk}\ {\isasymLongrightarrow}\ \isaconst{sri{\isacharunderscore}{\kern0pt}dx}\ \isavar{P}\ \isavar{{\isasymGamma}}\ {\isacharparenleft}{\kern0pt}{\isacharbrackleft}{\kern0pt}\isavar{i}{\isasymZpinj}\isavar{a}{\isacharbrackright}{\kern0pt}\isavar{c}{\isacharparenright}{\kern0pt}}%
}%
\SNIP{Hybrids-Paper-Statements:thm:rkx-ne-sym-0}{%
\isakeywordONE{thm}\isamarkupfalse%
\ rkx{\isacharunderscore}{\kern0pt}ne{\isacharunderscore}{\kern0pt}sym%
\isanewline%
}%
\SNIP{Hybrids-Paper-Statements:thm:rkx-ne-sym-1}{%
\isa{\isavar{P}\ {\isasymC}{\isasymlbrakk}\isavar{{\isasymGamma}}\ {\isasymturnstile}\ \isavar{a}\ \isactrlbold {\isasymnoteq}\ \isavar{b}{\isasymrbrakk}\ {\isasymLongrightarrow}\ \isaconst{sri{\isacharunderscore}{\kern0pt}dx}\ \isavar{P}\ \isavar{{\isasymGamma}}\ {\isacharparenleft}{\kern0pt}\isavar{b}\ \isactrlbold {\isasymnoteq}\ \isavar{a}{\isacharparenright}{\kern0pt}}%
}%
\SNIP{Hybrids-Paper-Statements:thm:rkx-negE-0}{%
\isakeywordONE{thm}\isamarkupfalse%
\ rkx{\isacharunderscore}{\kern0pt}negE%
\isanewline%
}%
\SNIP{Hybrids-Paper-Statements:thm:rkx-negE-1}{%
\isa{{\isasymlbrakk}\isavar{P}\ {\isasymC}{\isasymlbrakk}\isavar{{\isasymGamma}}\ {\isasymturnstile}\ \isactrlbold {\isasymnot}\isavar{a}{\isasymrbrakk}{\isacharsemicolon}{\kern0pt}\ \isavar{P}\ {\isasymC}{\isasymlbrakk}\isavar{{\isasymGamma}}\ {\isasymturnstile}\ \isavar{a}{\isasymrbrakk}{\isacharsemicolon}{\kern0pt}\ \isaconst{wftx}\ \isafree{E}\ \isavar{c}{\isasymrbrakk}\ {\isasymLongrightarrow}\ \isaconst{sri{\isacharunderscore}{\kern0pt}dx}\ \isavar{P}\ \isavar{{\isasymGamma}}\ \isavar{c}}%
}%
\SNIP{Hybrids-Paper-Statements:thm:rkx-not-allE-0}{%
\isakeywordONE{thm}\isamarkupfalse%
\ rkx{\isacharunderscore}{\kern0pt}not{\isacharunderscore}{\kern0pt}allE%
\isanewline%
}%
\SNIP{Hybrids-Paper-Statements:thm:rkx-not-allE-1}{%
\isa{{\isasymlbrakk}\isavar{P}\ {\isasymC}{\isasymlbrakk}\isavar{{\isasymGamma}}\ {\isasymturnstile}\ \isactrlbold {\isasymnot}\isactrlbold A\ \isactrlbold {\isasymcdot}\ \isavar{f}{\isasymrbrakk}{\isacharsemicolon}{\kern0pt}\ \isavar{P}\ {\isasymC}{\isasymlbrakk}\isactrlbold v\isactrlsub {\isadigit{0}}\ \isactrlbold N\ {\isasymtriangleright}\ \isactrlbold {\isasymnot}{\isacharparenleft}{\kern0pt}{\isasymupharpoonleft}\isavar{f}{\isacharparenright}{\kern0pt}\ \isactrlbold {\isasymcdot}\ \isactrlbold v\isactrlsub {\isadigit{0}}\ {\isasymtriangleright}\ {\isasymupharpoonleft}\isavar{{\isasymGamma}}\ {\isasymturnstile}\ {\isasymupharpoonleft}\isavar{c}{\isasymrbrakk}{\isasymrbrakk}\ {\isasymLongrightarrow}\ \isaconst{sri{\isacharunderscore}{\kern0pt}dx}\ \isavar{P}\ \isavar{{\isasymGamma}}\ \isavar{c}}%
}%
\SNIP{Hybrids-Paper-Statements:thm:rkx-not-allI-0}{%
\isakeywordONE{thm}\isamarkupfalse%
\ rkx{\isacharunderscore}{\kern0pt}not{\isacharunderscore}{\kern0pt}allI%
\isanewline%
}%
\SNIP{Hybrids-Paper-Statements:thm:rkx-not-allI-1}{%
\isa{{\isasymlbrakk}\isavar{P}\ {\isasymC}{\isasymlbrakk}\isavar{{\isasymGamma}}\ {\isasymturnstile}\ \isactrlbold {\isasymnot}\isavar{f}\ \isactrlbold {\isasymcdot}\ \isavar{a}{\isasymrbrakk}{\isacharsemicolon}{\kern0pt}\ \isavar{P}\ {\isasymC}{\isasymlbrakk}\isavar{{\isasymGamma}}\ {\isasymturnstile}\ \isavar{a}\ \isactrlbold N{\isasymrbrakk}{\isasymrbrakk}\ {\isasymLongrightarrow}\ \isaconst{sri{\isacharunderscore}{\kern0pt}dx}\ \isavar{P}\ \isavar{{\isasymGamma}}\ {\isacharparenleft}{\kern0pt}\isactrlbold {\isasymnot}\isactrlbold A\ \isactrlbold {\isasymcdot}\ \isavar{f}{\isacharparenright}{\kern0pt}}%
}%
\SNIP{Hybrids-Paper-Statements:thm:rkx-sub1-0}{%
\isakeywordONE{thm}\isamarkupfalse%
\ rkx{\isacharunderscore}{\kern0pt}sub{\isadigit{1}}%
\isanewline%
}%
\SNIP{Hybrids-Paper-Statements:thm:rkx-sub1-1}{%
\isa{{\isasymlbrakk}\isavar{P}\ {\isasymC}{\isasymlbrakk}\isavar{{\isasymGamma}}\ {\isasymturnstile}\ \isavar{c}{\isasymrbrakk}{\isacharsemicolon}{\kern0pt}\ \isaconst{wfcW}\ {\isacharparenleft}{\kern0pt}\isaconst{wftx}\ \isafree{E}{\isacharparenright}{\kern0pt}\ \isavar{{\isasymGamma}}{\isacharsemicolon}{\kern0pt}\ \isaconst{wftx}\ \isafree{E}\ \isavar{c}{\isacharsemicolon}{\kern0pt}\ \isaconst{wftx}\ \isafree{E}\ \isavar{s}{\isasymrbrakk}\ {\isasymLongrightarrow}\ \isaconst{sri{\isacharunderscore}{\kern0pt}dx}\ \isavar{P}\ {\isacharparenleft}{\kern0pt}{\isacharbrackleft}{\kern0pt}\isavar{v}{\isasymZpinj}\isavar{s}{\isacharbrackright}{\kern0pt}\isavar{{\isasymGamma}}{\isacharparenright}{\kern0pt}\ {\isacharparenleft}{\kern0pt}{\isacharbrackleft}{\kern0pt}\isavar{v}{\isasymZpinj}\isavar{s}{\isacharbrackright}{\kern0pt}\isavar{c}{\isacharparenright}{\kern0pt}}%
}%
\SNIP{Hybrids-Paper-Statements:thm:rkx-suc-TE-0}{%
\isakeywordONE{thm}\isamarkupfalse%
\ rkx{\isacharunderscore}{\kern0pt}suc{\isacharunderscore}{\kern0pt}TE%
\isanewline%
}%
\SNIP{Hybrids-Paper-Statements:thm:rkx-suc-TE-1}{%
\isa{\isavar{P}\ {\isasymC}{\isasymlbrakk}\isavar{{\isasymGamma}}\ {\isasymturnstile}\ \isactrlbold S\ \isavar{a}\ \isactrlbold N{\isasymrbrakk}\ {\isasymLongrightarrow}\ \isaconst{sri{\isacharunderscore}{\kern0pt}dx}\ \isavar{P}\ \isavar{{\isasymGamma}}\ {\isacharparenleft}{\kern0pt}\isavar{a}\ \isactrlbold N{\isacharparenright}{\kern0pt}}%
}%
\SNIP{Hybrids-Paper-Statements:thm:rkx-suc-TI-0}{%
\isakeywordONE{thm}\isamarkupfalse%
\ rkx{\isacharunderscore}{\kern0pt}suc{\isacharunderscore}{\kern0pt}TI%
\isanewline%
}%
\SNIP{Hybrids-Paper-Statements:thm:rkx-suc-TI-1}{%
\isa{\isavar{P}\ {\isasymC}{\isasymlbrakk}\isavar{{\isasymGamma}}\ {\isasymturnstile}\ \isavar{a}\ \isactrlbold N{\isasymrbrakk}\ {\isasymLongrightarrow}\ \isaconst{sri{\isacharunderscore}{\kern0pt}dx}\ \isavar{P}\ \isavar{{\isasymGamma}}\ {\isacharparenleft}{\kern0pt}\isactrlbold S\ \isavar{a}\ \isactrlbold N{\isacharparenright}{\kern0pt}}%
}%
\SNIP{Hybrids-Paper-Statements:thm:rkx-suc-eqE-0}{%
\isakeywordONE{thm}\isamarkupfalse%
\ rkx{\isacharunderscore}{\kern0pt}suc{\isacharunderscore}{\kern0pt}eqE%
\isanewline%
}%
\SNIP{Hybrids-Paper-Statements:thm:rkx-suc-eqE-1}{%
\isa{\isavar{P}\ {\isasymC}{\isasymlbrakk}\isavar{{\isasymGamma}}\ {\isasymturnstile}\ \isactrlbold S\ \isavar{a}\ \isactrlbold {\isacharequal}{\kern0pt}\ \isactrlbold S\ \isavar{b}{\isasymrbrakk}\ {\isasymLongrightarrow}\ \isaconst{sri{\isacharunderscore}{\kern0pt}dx}\ \isavar{P}\ \isavar{{\isasymGamma}}\ {\isacharparenleft}{\kern0pt}\isavar{a}\ \isactrlbold {\isacharequal}{\kern0pt}\ \isavar{b}{\isacharparenright}{\kern0pt}}%
}%
\SNIP{Hybrids-Paper-Statements:thm:rkx-suc-ne0-0}{%
\isakeywordONE{thm}\isamarkupfalse%
\ rkx{\isacharunderscore}{\kern0pt}suc{\isacharunderscore}{\kern0pt}ne{\isadigit{0}}%
\isanewline%
}%
\SNIP{Hybrids-Paper-Statements:thm:rkx-suc-ne0-1}{%
\isa{\isavar{P}\ {\isasymC}{\isasymlbrakk}\isavar{{\isasymGamma}}\ {\isasymturnstile}\ \isavar{a}\ \isactrlbold N{\isasymrbrakk}\ {\isasymLongrightarrow}\ \isaconst{sri{\isacharunderscore}{\kern0pt}dx}\ \isavar{P}\ \isavar{{\isasymGamma}}\ {\isacharparenleft}{\kern0pt}\isactrlbold S\ \isavar{a}\ \isactrlbold {\isasymnoteq}\ \isactrlbold {\isadigit{0}}{\isacharparenright}{\kern0pt}}%
}%
\SNIP{Hybrids-Paper-Statements:thm:rkx-suc-neE-0}{%
\isakeywordONE{thm}\isamarkupfalse%
\ rkx{\isacharunderscore}{\kern0pt}suc{\isacharunderscore}{\kern0pt}neE%
\isanewline%
}%
\SNIP{Hybrids-Paper-Statements:thm:rkx-suc-neE-1}{%
\isa{\isavar{P}\ {\isasymC}{\isasymlbrakk}\isavar{{\isasymGamma}}\ {\isasymturnstile}\ \isactrlbold S\ \isavar{a}\ \isactrlbold {\isasymnoteq}\ \isactrlbold S\ \isavar{b}{\isasymrbrakk}\ {\isasymLongrightarrow}\ \isaconst{sri{\isacharunderscore}{\kern0pt}dx}\ \isavar{P}\ \isavar{{\isasymGamma}}\ {\isacharparenleft}{\kern0pt}\isavar{a}\ \isactrlbold {\isasymnoteq}\ \isavar{b}{\isacharparenright}{\kern0pt}}%
}%
\SNIP{Hybrids-Paper-Statements:thm:rkx-suc-neI-0}{%
\isakeywordONE{thm}\isamarkupfalse%
\ rkx{\isacharunderscore}{\kern0pt}suc{\isacharunderscore}{\kern0pt}neI%
\isanewline%
}%
\SNIP{Hybrids-Paper-Statements:thm:rkx-suc-neI-1}{%
\isa{\isavar{P}\ {\isasymC}{\isasymlbrakk}\isavar{{\isasymGamma}}\ {\isasymturnstile}\ \isavar{a}\ \isactrlbold {\isasymnoteq}\ \isavar{b}{\isasymrbrakk}\ {\isasymLongrightarrow}\ \isaconst{sri{\isacharunderscore}{\kern0pt}dx}\ \isavar{P}\ \isavar{{\isasymGamma}}\ {\isacharparenleft}{\kern0pt}\isactrlbold S\ \isavar{a}\ \isactrlbold {\isasymnoteq}\ \isactrlbold S\ \isavar{b}{\isacharparenright}{\kern0pt}}%
}%
\SNIP{Hybrids-Paper-Statements:thm:rkx-true-eqI-0}{%
\isakeywordONE{thm}\isamarkupfalse%
\ rkx{\isacharunderscore}{\kern0pt}true{\isacharunderscore}{\kern0pt}eqI%
\isanewline%
}%
\SNIP{Hybrids-Paper-Statements:thm:rkx-true-eqI-1}{%
\isa{\isavar{P}\ {\isasymC}{\isasymlbrakk}\isavar{{\isasymGamma}}\ {\isasymturnstile}\ \isavar{a}{\isasymrbrakk}\ {\isasymLongrightarrow}\ \isaconst{sri{\isacharunderscore}{\kern0pt}dx}\ \isavar{P}\ \isavar{{\isasymGamma}}\ {\isacharparenleft}{\kern0pt}\isavar{a}\ \isactrlbold {\isacharequal}{\kern0pt}\ \isactrlbold n{\isadigit{1}}{\isacharparenright}{\kern0pt}}%
}%
\SNIP{Hybrids-Paper-Statements:thm:rkx-wk1-0}{%
\isakeywordONE{thm}\isamarkupfalse%
\ rkx{\isacharunderscore}{\kern0pt}wk{\isadigit{1}}%
\isanewline%
}%
\SNIP{Hybrids-Paper-Statements:thm:rkx-wk1-1}{%
\isa{\isavar{P}\ {\isasymC}{\isasymlbrakk}\isavar{{\isasymGamma}}\ {\isasymturnstile}\ \isavar{c}{\isasymrbrakk}\ {\isasymLongrightarrow}\ \isaconst{sri{\isacharunderscore}{\kern0pt}dx}\ \isavar{P}\ {\isacharparenleft}{\kern0pt}\isavar{a}\ {\isasymtriangleright}\ \isavar{{\isasymGamma}}{\isacharparenright}{\kern0pt}\ \isavar{c}}%
}%
\SNIP{Hybrids-Paper-Statements:thm:sri-F-no-hstep-0}{%
\isakeywordONE{thm}\isamarkupfalse%
\ sri{\isacharunderscore}{\kern0pt}F{\isacharunderscore}{\kern0pt}no{\isacharunderscore}{\kern0pt}hstep%
\isanewline%
}%
\SNIP{Hybrids-Paper-Statements:thm:sri-F-no-hstep-1}{%
\isa{\isavar{k}\ {\isasymin}\ \isafree{E}\ {\isasymLongrightarrow}\ {\isasymnot}\ \isaconst{hstepx}\ \isafree{E}\ {\isacharparenleft}{\kern0pt}\isaconst{sri{\isacharunderscore}{\kern0pt}F}\ \isavar{k}\ \isavar{ts}\ \isavar{b}{\isacharparenright}{\kern0pt}\ \isavar{c{\isacharprime}{\kern0pt}}}%
}%
\SNIP{Hybrids-Paper-Statements:thm:sri-Kmono-0}{%
\isakeywordONE{thm}\isamarkupfalse%
\ sri{\isacharunderscore}{\kern0pt}Kmono%
\isanewline%
}%
\SNIP{Hybrids-Paper-Statements:thm:sri-Kmono-1}{%
\isa{{\isasymlbrakk}{\isasymAnd}\isabound{j}{\isachardot}{\kern0pt}\ \isavar{Kp}\ \isabound{j}\ {\isasymLongrightarrow}\ \isavar{Kp{\isacharprime}{\kern0pt}}\ \isabound{j}{\isacharsemicolon}{\kern0pt}\ \isaconst{rkh}\ \isavar{L}\ \isavar{Kp}\ \isavar{s}\ \isavar{t}\ \isavar{w}{\isasymrbrakk}\ {\isasymLongrightarrow}\ \isaconst{rkh}\ \isavar{L}\ \isavar{Kp{\isacharprime}{\kern0pt}}\ \isavar{s}\ \isavar{t}\ \isavar{w}\isasep\isanewline%
}%
\SNIP{Hybrids-Paper-Statements:thm:sri-Kmono-2}{%
{\isasymlbrakk}{\isasymAnd}\isabound{j}{\isachardot}{\kern0pt}\ \isavar{Kp}\ \isabound{j}\ {\isasymLongrightarrow}\ \isavar{Kp{\isacharprime}{\kern0pt}}\ \isabound{j}{\isacharsemicolon}{\kern0pt}\ \isaconst{rko}\ \isavar{L}\ \isavar{Kp}\ \isavar{s}\ \isavar{t}\ \isavar{r}{\isasymrbrakk}\ {\isasymLongrightarrow}\ \isaconst{rko}\ \isavar{L}\ \isavar{Kp{\isacharprime}{\kern0pt}}\ \isavar{s}\ \isavar{t}\ \isavar{r}}%
}%
\SNIP{Hybrids-Paper-Statements:thm:sri-L-up-0}{%
\isakeywordONE{thm}\isamarkupfalse%
\ sri{\isacharunderscore}{\kern0pt}L{\isacharunderscore}{\kern0pt}up%
\isanewline%
}%
\SNIP{Hybrids-Paper-Statements:thm:sri-L-up-1}{%
\isa{\isaconst{sri{\isacharunderscore}{\kern0pt}L}\ \isavar{l}\ \isavar{{\isasymphi}}\ {\isasymLongrightarrow}\ {\isasymexists}\isabound{s}{\isachardot}{\kern0pt}\ \isaconst{rkT}\ \isabound{s}\ \isavar{{\isasymphi}}\ {\isasymlbrace}\isaconst{True}{\isasymrbrace}}%
}%
\SNIP{Hybrids-Paper-Statements:thm:sri-L-upO-0}{%
\isakeywordONE{thm}\isamarkupfalse%
\ sri{\isacharunderscore}{\kern0pt}L{\isacharunderscore}{\kern0pt}upO%
\isanewline%
}%
\SNIP{Hybrids-Paper-Statements:thm:sri-L-upO-1}{%
\isa{\isaconst{sri{\isacharunderscore}{\kern0pt}LO}\ \isavar{l}\ \isavar{{\isasymphi}}\ {\isasymLongrightarrow}\ {\isasymexists}\isabound{s}{\isachardot}{\kern0pt}\ \isaconst{rkTO}\ \isabound{s}\ \isavar{{\isasymphi}}\ {\isasymlbrace}\isaconst{True}{\isasymrbrace}}%
}%
\SNIP{Hybrids-Paper-Statements:thm:sri-Lcong-0}{%
\isakeywordONE{thm}\isamarkupfalse%
\ sri{\isacharunderscore}{\kern0pt}Lcong%
\isanewline%
}%
\SNIP{Hybrids-Paper-Statements:thm:sri-Lcong-1}{%
\isa{{\isasymlbrakk}{\isasymAnd}\isabound{j}\ \isabound{{\isasymphi}}{\isachardot}{\kern0pt}\ \isavar{Kp}\ \isabound{j}\ {\isasymLongrightarrow}\ \isavar{L}\ {\isacharparenleft}{\kern0pt}\isafree{lv}\ \isabound{j}{\isacharparenright}{\kern0pt}\ \isabound{{\isasymphi}}\ {\isacharequal}{\kern0pt}\ \isavar{L{\isacharprime}{\kern0pt}}\ {\isacharparenleft}{\kern0pt}\isafree{lv}\ \isabound{j}{\isacharparenright}{\kern0pt}\ \isabound{{\isasymphi}}{\isacharsemicolon}{\kern0pt}\ \isaconst{rkh}\ \isavar{L}\ \isavar{Kp}\ \isavar{s}\ \isavar{t}\ \isavar{w}{\isasymrbrakk}\ {\isasymLongrightarrow}\ \isaconst{rkh}\ \isavar{L{\isacharprime}{\kern0pt}}\ \isavar{Kp}\ \isavar{s}\ \isavar{t}\ \isavar{w}\isasep\isanewline%
}%
\SNIP{Hybrids-Paper-Statements:thm:sri-Lcong-2}{%
{\isasymlbrakk}{\isasymAnd}\isabound{j}\ \isabound{{\isasymphi}}{\isachardot}{\kern0pt}\ \isavar{Kp}\ \isabound{j}\ {\isasymLongrightarrow}\ \isavar{L}\ {\isacharparenleft}{\kern0pt}\isafree{lv}\ \isabound{j}{\isacharparenright}{\kern0pt}\ \isabound{{\isasymphi}}\ {\isacharequal}{\kern0pt}\ \isavar{L{\isacharprime}{\kern0pt}}\ {\isacharparenleft}{\kern0pt}\isafree{lv}\ \isabound{j}{\isacharparenright}{\kern0pt}\ \isabound{{\isasymphi}}{\isacharsemicolon}{\kern0pt}\ \isaconst{rko}\ \isavar{L}\ \isavar{Kp}\ \isavar{s}\ \isavar{t}\ \isavar{r}{\isasymrbrakk}\ {\isasymLongrightarrow}\ \isaconst{rko}\ \isavar{L{\isacharprime}{\kern0pt}}\ \isavar{Kp}\ \isavar{s}\ \isavar{t}\ \isavar{r}}%
}%
\SNIP{Hybrids-Paper-Statements:thm:sri-T-up-0}{%
\isakeywordONE{thm}\isamarkupfalse%
\ sri{\isacharunderscore}{\kern0pt}T{\isacharunderscore}{\kern0pt}up%
\isanewline%
}%
\SNIP{Hybrids-Paper-Statements:thm:sri-T-up-1}{%
\isa{\isaconst{sri{\isacharunderscore}{\kern0pt}T}\ \isavar{lam}\ \isavar{{\isasympsi}}\ {\isasymLongrightarrow}\ {\isasymexists}\isabound{s}{\isachardot}{\kern0pt}\ \isaconst{rkT}\ \isabound{s}\ \isavar{{\isasympsi}}\ {\isasymlbrace}\isaconst{True}{\isasymrbrace}}%
}%
\SNIP{Hybrids-Paper-Statements:thm:sri-ante-eq-0}{%
\isakeywordONE{thm}\isamarkupfalse%
\ sri{\isacharunderscore}{\kern0pt}ante{\isacharunderscore}{\kern0pt}eq%
\isanewline%
}%
\SNIP{Hybrids-Paper-Statements:thm:sri-ante-eq-1}{%
\isa{{\isasymlbrakk}\isavar{k}\ {\isasymin}\ \isafree{E}{\isacharsemicolon}{\kern0pt}\ \isaconst{length}\ \isavar{ss}\ {\isacharequal}{\kern0pt}\ \isafree{ar}\ \isavar{k}{\isacharsemicolon}{\kern0pt}\ \isaconst{list{\isacharunderscore}{\kern0pt}all{\isadigit{2}}}\ {\isacharparenleft}{\kern0pt}{\isasymlambda}\isabound{s}\ \isabound{t}{\isachardot}{\kern0pt}\ \isavar{{\isasymGamma}}\ {\isasymturnstile}\ \isabound{s}\ \isactrlbold {\isacharequal}{\kern0pt}\ \isabound{t}{\isacharparenright}{\kern0pt}\ \isavar{ss}\ \isavar{ts}{\isacharsemicolon}{\kern0pt}\ \isavar{{\isasymGamma}}\ {\isasymturnstile}\ \isafree{ante}\ \isavar{k}\ \isavar{ss}{\isasymrbrakk}\ {\isasymLongrightarrow}\ \isavar{{\isasymGamma}}\ {\isasymturnstile}\ \isafree{ante}\ \isavar{k}\ \isavar{ts}}%
}%
\SNIP{Hybrids-Paper-Statements:thm:sri-ante-eq1-0}{%
\isakeywordONE{thm}\isamarkupfalse%
\ sri{\isacharunderscore}{\kern0pt}ante{\isacharunderscore}{\kern0pt}eq{\isadigit{1}}%
\isanewline%
}%
\SNIP{Hybrids-Paper-Statements:thm:sri-ante-eq1-1}{%
\isa{{\isasymlbrakk}\isavar{{\isasymGamma}}\ {\isasymturnstile}\ \isavar{s}\ \isactrlbold {\isacharequal}{\kern0pt}\ \isavar{t}{\isacharsemicolon}{\kern0pt}\ \isavar{k}\ {\isasymin}\ \isafree{E}{\isacharsemicolon}{\kern0pt}\ \isaconst{length}\ {\isacharparenleft}{\kern0pt}\isavar{pre}\ {\isacharat}{\kern0pt}\ \isavar{s}\ {\isacharhash}{\kern0pt}\ \isavar{post}{\isacharparenright}{\kern0pt}\ {\isacharequal}{\kern0pt}\ \isafree{ar}\ \isavar{k}{\isacharsemicolon}{\kern0pt}\ {\isasymforall}\isabound{u}{\isasymin}\isaconst{set}\ {\isacharparenleft}{\kern0pt}\isavar{pre}\ {\isacharat}{\kern0pt}\ \isavar{post}{\isacharparenright}{\kern0pt}{\isachardot}{\kern0pt}\ \isaconst{wftx}\ \isafree{E}\ \isabound{u}{\isacharsemicolon}{\kern0pt}\ \isavar{{\isasymGamma}}\ {\isasymturnstile}\ \isafree{ante}\ \isavar{k}\ {\isacharparenleft}{\kern0pt}\isavar{pre}\ {\isacharat}{\kern0pt}\ \isavar{s}\ {\isacharhash}{\kern0pt}\ \isavar{post}{\isacharparenright}{\kern0pt}{\isasymrbrakk}\ {\isasymLongrightarrow}\ \isavar{{\isasymGamma}}\ {\isasymturnstile}\ \isafree{ante}\ \isavar{k}\ {\isacharparenleft}{\kern0pt}\isavar{pre}\ {\isacharat}{\kern0pt}\ \isavar{t}\ {\isacharhash}{\kern0pt}\ \isavar{post}{\isacharparenright}{\kern0pt}}%
}%
\SNIP{Hybrids-Paper-Statements:thm:sri-ante-eq-gen-0}{%
\isakeywordONE{thm}\isamarkupfalse%
\ sri{\isacharunderscore}{\kern0pt}ante{\isacharunderscore}{\kern0pt}eq{\isacharunderscore}{\kern0pt}gen%
\isanewline%
}%
\SNIP{Hybrids-Paper-Statements:thm:sri-ante-eq-gen-1}{%
\isa{{\isasymlbrakk}\isaconst{list{\isacharunderscore}{\kern0pt}all{\isadigit{2}}}\ {\isacharparenleft}{\kern0pt}{\isasymlambda}\isabound{s}\ \isabound{t}{\isachardot}{\kern0pt}\ \isavar{{\isasymGamma}}\ {\isasymturnstile}\ \isabound{s}\ \isactrlbold {\isacharequal}{\kern0pt}\ \isabound{t}{\isacharparenright}{\kern0pt}\ \isavar{ss}\ \isavar{ts}{\isacharsemicolon}{\kern0pt}\ \isavar{k}\ {\isasymin}\ \isafree{E}{\isacharsemicolon}{\kern0pt}\ \isaconst{length}\ \isavar{pre}\ {\isacharplus}{\kern0pt}\ \isaconst{length}\ \isavar{ss}\ {\isacharequal}{\kern0pt}\ \isafree{ar}\ \isavar{k}{\isacharsemicolon}{\kern0pt}\ {\isasymforall}\isabound{u}{\isasymin}\isaconst{set}\ \isavar{pre}{\isachardot}{\kern0pt}\ \isaconst{wftx}\ \isafree{E}\ \isabound{u}{\isacharsemicolon}{\kern0pt}\ \isavar{{\isasymGamma}}\ {\isasymturnstile}\ \isafree{ante}\ \isavar{k}\ {\isacharparenleft}{\kern0pt}\isavar{pre}\ {\isacharat}{\kern0pt}\ \isavar{ss}{\isacharparenright}{\kern0pt}{\isasymrbrakk}\ {\isasymLongrightarrow}\ \isavar{{\isasymGamma}}\ {\isasymturnstile}\ \isafree{ante}\ \isavar{k}\ {\isacharparenleft}{\kern0pt}\isavar{pre}\ {\isacharat}{\kern0pt}\ \isavar{ts}{\isacharparenright}{\kern0pt}}%
}%
\SNIP{Hybrids-Paper-Statements:thm:sri-anti-0}{%
\isakeywordONE{thm}\isamarkupfalse%
\ sri{\isacharunderscore}{\kern0pt}anti%
\isanewline%
}%
\SNIP{Hybrids-Paper-Statements:thm:sri-anti-1}{%
\isa{{\isasymlbrakk}{\isasymAnd}\isabound{j}{\isachardot}{\kern0pt}\ \isavar{Kp}\ \isabound{j}\ {\isasymLongrightarrow}\ \isavar{Kp{\isacharprime}{\kern0pt}}\ \isabound{j}{\isacharsemicolon}{\kern0pt}\ {\isasymAnd}\isabound{l}\ \isabound{{\isasymphi}}{\isachardot}{\kern0pt}\ \isavar{L{\isacharprime}{\kern0pt}}\ \isabound{l}\ \isabound{{\isasymphi}}\ {\isasymLongrightarrow}\ \isavar{L}\ \isabound{l}\ \isabound{{\isasymphi}}{\isacharsemicolon}{\kern0pt}\ \isaconst{rkh}\ \isavar{L}\ \isavar{Kp}\ \isavar{s}\ \isavar{t}\ \isavar{w}{\isasymrbrakk}\ {\isasymLongrightarrow}\ \isaconst{rkh}\ \isavar{L{\isacharprime}{\kern0pt}}\ \isavar{Kp{\isacharprime}{\kern0pt}}\ \isavar{s}\ \isavar{t}\ \isavar{w}\isasep\isanewline%
}%
\SNIP{Hybrids-Paper-Statements:thm:sri-anti-2}{%
{\isasymlbrakk}{\isasymAnd}\isabound{j}{\isachardot}{\kern0pt}\ \isavar{Kp}\ \isabound{j}\ {\isasymLongrightarrow}\ \isavar{Kp{\isacharprime}{\kern0pt}}\ \isabound{j}{\isacharsemicolon}{\kern0pt}\ {\isasymAnd}\isabound{l}\ \isabound{{\isasymphi}}{\isachardot}{\kern0pt}\ \isavar{L{\isacharprime}{\kern0pt}}\ \isabound{l}\ \isabound{{\isasymphi}}\ {\isasymLongrightarrow}\ \isavar{L}\ \isabound{l}\ \isabound{{\isasymphi}}{\isacharsemicolon}{\kern0pt}\ \isaconst{rko}\ \isavar{L}\ \isavar{Kp}\ \isavar{s}\ \isavar{t}\ \isavar{r}{\isasymrbrakk}\ {\isasymLongrightarrow}\ \isaconst{rko}\ \isavar{L{\isacharprime}{\kern0pt}}\ \isavar{Kp{\isacharprime}{\kern0pt}}\ \isavar{s}\ \isavar{t}\ \isavar{r}}%
}%
\SNIP{Hybrids-Paper-Statements:thm:sri-anti-inst-0}{%
\isakeywordONE{thm}\isamarkupfalse%
\ sri{\isacharunderscore}{\kern0pt}anti{\isacharunderscore}{\kern0pt}inst%
\isanewline%
}%
\SNIP{Hybrids-Paper-Statements:thm:sri-anti-inst-1}{%
\isa{{\isasymlbrakk}{\isasymAnd}\isabound{j}{\isachardot}{\kern0pt}\ \isavar{Kp}\ \isabound{j}\ {\isasymLongrightarrow}\ \isavar{Kp{\isacharprime}{\kern0pt}}\ \isabound{j}{\isacharsemicolon}{\kern0pt}\ {\isasymAnd}\isabound{k}\ \isabound{ns}{\isachardot}{\kern0pt}\ {\isasymlbrakk}\isabound{k}\ {\isasymin}\ \isafree{E}{\isacharsemicolon}{\kern0pt}\ \isaconst{length}\ \isabound{ns}\ {\isacharequal}{\kern0pt}\ \isafree{ar}\ \isabound{k}{\isacharsemicolon}{\kern0pt}\ \isavar{L{\isacharprime}{\kern0pt}}\ {\isacharparenleft}{\kern0pt}\isafree{lv}\ \isabound{k}{\isacharparenright}{\kern0pt}\ {\isacharparenleft}{\kern0pt}\isafree{ante}\ \isabound{k}\ {\isacharparenleft}{\kern0pt}\isaconst{map}\ \isaconst{trm{\isacharunderscore}{\kern0pt}num}\ \isabound{ns}{\isacharparenright}{\kern0pt}{\isacharparenright}{\kern0pt}{\isasymrbrakk}\ {\isasymLongrightarrow}\ \isavar{L}\ {\isacharparenleft}{\kern0pt}\isafree{lv}\ \isabound{k}{\isacharparenright}{\kern0pt}\ {\isacharparenleft}{\kern0pt}\isafree{ante}\ \isabound{k}\ {\isacharparenleft}{\kern0pt}\isaconst{map}\ \isaconst{trm{\isacharunderscore}{\kern0pt}num}\ \isabound{ns}{\isacharparenright}{\kern0pt}{\isacharparenright}{\kern0pt}{\isacharsemicolon}{\kern0pt}\ \isaconst{rkh}\ \isavar{L}\ \isavar{Kp}\ \isavar{s}\ \isavar{t}\ \isavar{w}{\isasymrbrakk}\ {\isasymLongrightarrow}\ \isaconst{rkh}\ \isavar{L{\isacharprime}{\kern0pt}}\ \isavar{Kp{\isacharprime}{\kern0pt}}\ \isavar{s}\ \isavar{t}\ \isavar{w}\isasep\isanewline%
}%
\SNIP{Hybrids-Paper-Statements:thm:sri-anti-inst-2}{%
{\isasymlbrakk}{\isasymAnd}\isabound{j}{\isachardot}{\kern0pt}\ \isavar{Kp}\ \isabound{j}\ {\isasymLongrightarrow}\ \isavar{Kp{\isacharprime}{\kern0pt}}\ \isabound{j}{\isacharsemicolon}{\kern0pt}\ {\isasymAnd}\isabound{k}\ \isabound{ns}{\isachardot}{\kern0pt}\ {\isasymlbrakk}\isabound{k}\ {\isasymin}\ \isafree{E}{\isacharsemicolon}{\kern0pt}\ \isaconst{length}\ \isabound{ns}\ {\isacharequal}{\kern0pt}\ \isafree{ar}\ \isabound{k}{\isacharsemicolon}{\kern0pt}\ \isavar{L{\isacharprime}{\kern0pt}}\ {\isacharparenleft}{\kern0pt}\isafree{lv}\ \isabound{k}{\isacharparenright}{\kern0pt}\ {\isacharparenleft}{\kern0pt}\isafree{ante}\ \isabound{k}\ {\isacharparenleft}{\kern0pt}\isaconst{map}\ \isaconst{trm{\isacharunderscore}{\kern0pt}num}\ \isabound{ns}{\isacharparenright}{\kern0pt}{\isacharparenright}{\kern0pt}{\isasymrbrakk}\ {\isasymLongrightarrow}\ \isavar{L}\ {\isacharparenleft}{\kern0pt}\isafree{lv}\ \isabound{k}{\isacharparenright}{\kern0pt}\ {\isacharparenleft}{\kern0pt}\isafree{ante}\ \isabound{k}\ {\isacharparenleft}{\kern0pt}\isaconst{map}\ \isaconst{trm{\isacharunderscore}{\kern0pt}num}\ \isabound{ns}{\isacharparenright}{\kern0pt}{\isacharparenright}{\kern0pt}{\isacharsemicolon}{\kern0pt}\ \isaconst{rko}\ \isavar{L}\ \isavar{Kp}\ \isavar{s}\ \isavar{t}\ \isavar{r}{\isasymrbrakk}\ {\isasymLongrightarrow}\ \isaconst{rko}\ \isavar{L{\isacharprime}{\kern0pt}}\ \isavar{Kp{\isacharprime}{\kern0pt}}\ \isavar{s}\ \isavar{t}\ \isavar{r}}%
}%
\SNIP{Hybrids-Paper-Statements:thm:sri-base-agree-0}{%
\isakeywordONE{thm}\isamarkupfalse%
\ sri{\isacharunderscore}{\kern0pt}base{\isacharunderscore}{\kern0pt}agree%
\isanewline%
}%
\SNIP{Hybrids-Paper-Statements:thm:sri-base-agree-1}{%
\isa{\isaconst{wft}\ \isavar{t}\ {\isasymLongrightarrow}\ {\isacharparenleft}{\kern0pt}{\isasymexists}\isabound{s}{\isachardot}{\kern0pt}\ \isaconst{rko}\ \isavar{L}\ \isavar{Kp}\ \isabound{s}\ \isavar{t}\ \isavar{r}{\isacharparenright}{\kern0pt}\ {\isacharequal}{\kern0pt}\ {\isacharparenleft}{\kern0pt}{\isasymexists}\isabound{s}{\isachardot}{\kern0pt}\ \isaconst{gsem{\isachardot}{\kern0pt}gwosr}\ \isaconst{sri{\isacharunderscore}{\kern0pt}bS}\ \isabound{s}\ \isavar{t}\ \isavar{r}{\isacharparenright}{\kern0pt}}%
}%
\SNIP{Hybrids-Paper-Statements:thm:sri-cbody-bsub-0}{%
\isakeywordONE{thm}\isamarkupfalse%
\ sri{\isacharunderscore}{\kern0pt}cbody{\isacharunderscore}{\kern0pt}bsub%
\isanewline%
}%
\SNIP{Hybrids-Paper-Statements:thm:sri-cbody-bsub-1}{%
\isa{\isaconst{bsub}\ \isavar{Y}\ {\isacharparenleft}{\kern0pt}\isaconst{sri{\isacharunderscore}{\kern0pt}F}\ \isavar{k}\ {\isacharbrackleft}{\kern0pt}\isactrlbold v\isactrlsub {\isadigit{0}}{\isacharbrackright}{\kern0pt}\ {\isacharparenleft}{\kern0pt}{\isasymupharpoonleft}{\isacharparenleft}{\kern0pt}\isactrlbold {\isadigit{0}}\ \isactrlbold {\isacharequal}{\kern0pt}\ \isactrlbold n{\isadigit{1}}{\isacharparenright}{\kern0pt}{\isacharparenright}{\kern0pt}{\isacharparenright}{\kern0pt}\ {\isacharequal}{\kern0pt}\ \isaconst{sri{\isacharunderscore}{\kern0pt}F}\ \isavar{k}\ {\isacharbrackleft}{\kern0pt}\isavar{Y}{\isacharbrackright}{\kern0pt}\ {\isacharparenleft}{\kern0pt}\isactrlbold {\isadigit{0}}\ \isactrlbold {\isacharequal}{\kern0pt}\ \isactrlbold n{\isadigit{1}}{\isacharparenright}{\kern0pt}}%
}%
\SNIP{Hybrids-Paper-Statements:thm:sri-cert-allT-0}{%
\isakeywordONE{thm}\isamarkupfalse%
\ sri{\isacharunderscore}{\kern0pt}cert{\isacharunderscore}{\kern0pt}allT%
\isanewline%
}%
\SNIP{Hybrids-Paper-Statements:thm:sri-cert-allT-1}{%
\isa{{\isasymemptyset}\ {\isasymturnstile}\ \isactrlbold A\ \isactrlbold {\isasymcdot}\ \isavar{w}\ {\isasymLongrightarrow}\ {\isacharbraceleft}{\kern0pt}{\isacharbar}{\kern0pt}\isactrlbold v\isactrlsub {\isadigit{0}}\ \isactrlbold N{\isacharbar}{\kern0pt}{\isacharbraceright}{\kern0pt}\ {\isasymturnstile}\ {\isacharparenleft}{\kern0pt}{\isasymupharpoonleft}\isavar{w}{\isacharparenright}{\kern0pt}\ \isactrlbold {\isasymcdot}\ \isactrlbold v\isactrlsub {\isadigit{0}}}%
}%
\SNIP{Hybrids-Paper-Statements:thm:sri-cert-rga-0}{%
\isakeywordONE{thm}\isamarkupfalse%
\ sri{\isacharunderscore}{\kern0pt}cert{\isacharunderscore}{\kern0pt}rga%
\isanewline%
}%
\SNIP{Hybrids-Paper-Statements:thm:sri-cert-rga-1}{%
\isa{\isaconst{entails}\ {\isasymemptyset}\ \isavar{c}\ {\isasymLongrightarrow}\ {\isasymemptyset}\ {\isasymturnstile}\ \isavar{c}}%
}%
\SNIP{Hybrids-Paper-Statements:thm:sri-cfix-elim-0}{%
\isakeywordONE{thm}\isamarkupfalse%
\ sri{\isacharunderscore}{\kern0pt}cfix{\isacharunderscore}{\kern0pt}elim%
\isanewline%
}%
\SNIP{Hybrids-Paper-Statements:thm:sri-cfix-elim-1}{%
\isa{{\isasymlbrakk}\isavar{k}\ {\isasymin}\ \isafree{E}{\isacharsemicolon}{\kern0pt}\ \isafree{ar}\ \isavar{k}\ {\isacharequal}{\kern0pt}\ {\isadigit{1}}{\isacharsemicolon}{\kern0pt}\ {\isasymAnd}\isabound{t}{\isachardot}{\kern0pt}\ \isafree{ante}\ \isavar{k}\ {\isacharbrackleft}{\kern0pt}\isabound{t}{\isacharbrackright}{\kern0pt}\ {\isacharequal}{\kern0pt}\ \isabound{t}{\isasymrbrakk}\ {\isasymLongrightarrow}\ {\isacharbraceleft}{\kern0pt}{\isacharbar}{\kern0pt}\isaconst{sri{\isacharunderscore}{\kern0pt}cfix}\ \isavar{k}{\isacharbar}{\kern0pt}{\isacharbraceright}{\kern0pt}\ {\isasymturnstile}\ \isactrlbold {\isadigit{0}}\ \isactrlbold {\isacharequal}{\kern0pt}\ \isactrlbold n{\isadigit{1}}}%
}%
\SNIP{Hybrids-Paper-Statements:thm:sri-common-bound-0}{%
\isakeywordONE{thm}\isamarkupfalse%
\ sri{\isacharunderscore}{\kern0pt}common{\isacharunderscore}{\kern0pt}bound%
\isanewline%
}%
\SNIP{Hybrids-Paper-Statements:thm:sri-common-bound-1}{%
\isa{{\isasymforall}\isabound{i}{\isacharless}{\kern0pt}\isavar{n}{\isachardot}{\kern0pt}\ {\isasymexists}\isabound{s{\isacharprime}{\kern0pt}}{\isachardot}{\kern0pt}\ \isaconst{rko}\ \isavar{L}\ \isavar{Kp}\ \isabound{s{\isacharprime}{\kern0pt}}\ {\isacharparenleft}{\kern0pt}\isavar{us}\ {\isacharbang}{\kern0pt}\ \isabound{i}{\isacharparenright}{\kern0pt}\ {\isacharparenleft}{\kern0pt}\isavar{ns}\ {\isacharbang}{\kern0pt}\ \isabound{i}{\isacharparenright}{\kern0pt}\ {\isasymLongrightarrow}\ {\isasymexists}\isabound{s}{\isachardot}{\kern0pt}\ {\isasymforall}\isabound{i}{\isacharless}{\kern0pt}\isavar{n}{\isachardot}{\kern0pt}\ \isaconst{rko}\ \isavar{L}\ \isavar{Kp}\ \isabound{s}\ {\isacharparenleft}{\kern0pt}\isavar{us}\ {\isacharbang}{\kern0pt}\ \isabound{i}{\isacharparenright}{\kern0pt}\ {\isacharparenleft}{\kern0pt}\isavar{ns}\ {\isacharbang}{\kern0pt}\ \isabound{i}{\isacharparenright}{\kern0pt}}%
}%
\SNIP{Hybrids-Paper-Statements:thm:sri-common-step-0}{%
\isakeywordONE{thm}\isamarkupfalse%
\ sri{\isacharunderscore}{\kern0pt}common{\isacharunderscore}{\kern0pt}step%
\isanewline%
}%
\SNIP{Hybrids-Paper-Statements:thm:sri-common-step-1}{%
\isa{{\isasymforall}\isabound{i}{\isacharless}{\kern0pt}\isavar{m}{\isachardot}{\kern0pt}\ {\isasymexists}\isabound{s}{\isachardot}{\kern0pt}\ \isaconst{rko}\ \isavar{L}\ \isavar{Kp}\ \isabound{s}\ {\isacharparenleft}{\kern0pt}\isavar{ts}\ {\isacharbang}{\kern0pt}\ \isabound{i}{\isacharparenright}{\kern0pt}\ {\isacharparenleft}{\kern0pt}\isavar{ns}\ {\isacharbang}{\kern0pt}\ \isabound{i}{\isacharparenright}{\kern0pt}\ {\isasymLongrightarrow}\ {\isasymexists}\isabound{s}{\isachardot}{\kern0pt}\ {\isasymforall}\isabound{i}{\isacharless}{\kern0pt}\isavar{m}{\isachardot}{\kern0pt}\ \isaconst{rko}\ \isavar{L}\ \isavar{Kp}\ \isabound{s}\ {\isacharparenleft}{\kern0pt}\isavar{ts}\ {\isacharbang}{\kern0pt}\ \isabound{i}{\isacharparenright}{\kern0pt}\ {\isacharparenleft}{\kern0pt}\isavar{ns}\ {\isacharbang}{\kern0pt}\ \isabound{i}{\isacharparenright}{\kern0pt}}%
}%
\SNIP{Hybrids-Paper-Statements:thm:sri-down-gen-0}{%
\isakeywordONE{thm}\isamarkupfalse%
\ sri{\isacharunderscore}{\kern0pt}down{\isacharunderscore}{\kern0pt}gen%
\isanewline%
}%
\SNIP{Hybrids-Paper-Statements:thm:sri-down-gen-1}{%
\isa{\isaconst{rkh}\ \isavar{L}\ {\isacharparenleft}{\kern0pt}{\isasymlambda}{\isacharunderscore}{\kern0pt}{\isachardot}{\kern0pt}\ \isaconst{True}{\isacharparenright}{\kern0pt}\ \isavar{s}\ \isavar{t}\ \isavar{w}\ {\isasymLongrightarrow}\ \isaconst{sri{\isacharunderscore}{\kern0pt}okE}\ \isavar{P}\ \isavar{t}\ {\isasymlongrightarrow}\ \isaconst{rkh}\ \isavar{L}\ \isavar{P}\ \isavar{s}\ \isavar{t}\ \isavar{w}\ {\isasymand}\ \isaconst{sri{\isacharunderscore}{\kern0pt}okh}\ \isavar{P}\ \isavar{w}\isasep\isanewline%
}%
\SNIP{Hybrids-Paper-Statements:thm:sri-down-gen-2}{%
\isaconst{rko}\ \isavar{L}\ {\isacharparenleft}{\kern0pt}{\isasymlambda}{\isacharunderscore}{\kern0pt}{\isachardot}{\kern0pt}\ \isaconst{True}{\isacharparenright}{\kern0pt}\ \isavar{s}\ \isavar{t}\ \isavar{r}\ {\isasymLongrightarrow}\ \isaconst{sri{\isacharunderscore}{\kern0pt}okE}\ \isavar{P}\ \isavar{t}\ {\isasymlongrightarrow}\ \isaconst{rko}\ \isavar{L}\ \isavar{P}\ \isavar{s}\ \isavar{t}\ \isavar{r}}%
}%
\SNIP{Hybrids-Paper-Statements:thm:sri-dx-nind-0}{%
\isakeywordONE{thm}\isamarkupfalse%
\ sri{\isacharunderscore}{\kern0pt}dx{\isacharunderscore}{\kern0pt}nind%
\isanewline%
}%
\SNIP{Hybrids-Paper-Statements:thm:sri-dx-nind-1}{%
\isa{\isaconst{sri{\isacharunderscore}{\kern0pt}nind}\ \isavar{P}\ \isavar{{\isasymGamma}}\ \isavar{c}\ {\isasymLongrightarrow}\ \isaconst{sri{\isacharunderscore}{\kern0pt}dx}\ \isavar{P}\ \isavar{{\isasymGamma}}\ \isavar{c}}%
}%
\SNIP{Hybrids-Paper-Statements:thm:sri-dx-rga-0}{%
\isakeywordONE{thm}\isamarkupfalse%
\ sri{\isacharunderscore}{\kern0pt}dx{\isacharunderscore}{\kern0pt}rga%
\isanewline%
}%
\SNIP{Hybrids-Paper-Statements:thm:sri-dx-rga-1}{%
\isa{\isavar{P}\ {\isasymD}{\isasymlbrakk}\isavar{{\isasymGamma}}\ {\isasymturnstile}\ \isavar{c}{\isasymrbrakk}\ {\isasymLongrightarrow}\ \isaconst{sri{\isacharunderscore}{\kern0pt}dx}\ \isavar{P}\ \isavar{{\isasymGamma}}\ \isavar{c}}%
}%
\SNIP{Hybrids-Paper-Statements:thm:sri-dx-split-0}{%
\isakeywordONE{thm}\isamarkupfalse%
\ sri{\isacharunderscore}{\kern0pt}dx{\isacharunderscore}{\kern0pt}split%
\isanewline%
}%
\SNIP{Hybrids-Paper-Statements:thm:sri-dx-split-1}{%
\isa{\isaconst{sri{\isacharunderscore}{\kern0pt}derives}\ \isavar{P}\ \isavar{{\isasymGamma}}\ \isavar{c}\ {\isasymLongrightarrow}\ \isaconst{sri{\isacharunderscore}{\kern0pt}dx}\ \isavar{P}\ \isavar{{\isasymGamma}}\ \isavar{c}\ {\isasymor}\ \isaconst{sri{\isacharunderscore}{\kern0pt}IB}\ \isafree{bnd}\ \isavar{P}\ \isavar{{\isasymGamma}}\ \isavar{c}\ {\isasymor}\ \isaconst{sri{\isacharunderscore}{\kern0pt}E}\ \isavar{P}\ \isavar{{\isasymGamma}}\ \isavar{c}\ {\isasymor}\ \isafree{X}\ \isavar{P}\ \isavar{{\isasymGamma}}\ \isavar{c}}%
}%
\SNIP{Hybrids-Paper-Statements:thm:sri-dx-wrows-0}{%
\isakeywordONE{thm}\isamarkupfalse%
\ sri{\isacharunderscore}{\kern0pt}dx{\isacharunderscore}{\kern0pt}wrows%
\isanewline%
}%
\SNIP{Hybrids-Paper-Statements:thm:sri-dx-wrows-1}{%
\isa{\isaconst{sri{\isacharunderscore}{\kern0pt}wrows}\ \isavar{P}\ \isavar{{\isasymGamma}}\ \isavar{c}\ {\isasymLongrightarrow}\ \isaconst{sri{\isacharunderscore}{\kern0pt}dx}\ \isavar{P}\ \isavar{{\isasymGamma}}\ \isavar{c}}%
}%
\SNIP{Hybrids-Paper-Statements:thm:sri-embed-0}{%
\isakeywordONE{thm}\isamarkupfalse%
\ sri{\isacharunderscore}{\kern0pt}embed%
\isanewline%
}%
\SNIP{Hybrids-Paper-Statements:thm:sri-embed-1}{%
\isa{\isaconst{entails}\ \isavar{H}\ \isavar{c}\ {\isasymLongrightarrow}\ \isavar{H}\ {\isasymturnstile}\ \isavar{c}}%
}%
\SNIP{Hybrids-Paper-Statements:thm:sri-empty-E-0}{%
\isakeywordONE{thm}\isamarkupfalse%
\ sri{\isacharunderscore}{\kern0pt}empty{\isacharunderscore}{\kern0pt}E%
\isanewline%
}%
\SNIP{Hybrids-Paper-Statements:thm:sri-empty-E-1}{%
\isa{\isafree{E}\ {\isacharequal}{\kern0pt}\ {\isacharbraceleft}{\kern0pt}{\isacharbraceright}{\kern0pt}\ {\isasymLongrightarrow}\ {\isasymnot}\ \isaconst{sri{\isacharunderscore}{\kern0pt}E}\ \isavar{P}\ \isavar{{\isasymGamma}}\ \isavar{c}}%
}%
\SNIP{Hybrids-Paper-Statements:thm:sri-empty-I-0}{%
\isakeywordONE{thm}\isamarkupfalse%
\ sri{\isacharunderscore}{\kern0pt}empty{\isacharunderscore}{\kern0pt}I%
\isanewline%
}%
\SNIP{Hybrids-Paper-Statements:thm:sri-empty-I-1}{%
\isa{\isafree{E}\ {\isacharequal}{\kern0pt}\ {\isacharbraceleft}{\kern0pt}{\isacharbraceright}{\kern0pt}\ {\isasymLongrightarrow}\ {\isasymnot}\ \isaconst{sri{\isacharunderscore}{\kern0pt}IB}\ \isafree{bnd}\ \isavar{P}\ \isavar{{\isasymGamma}}\ \isavar{c}}%
}%
\SNIP{Hybrids-Paper-Statements:thm:sri-empty-ev1-0}{%
\isakeywordONE{thm}\isamarkupfalse%
\ sri{\isacharunderscore}{\kern0pt}empty{\isacharunderscore}{\kern0pt}ev{\isadigit{1}}%
\isanewline%
}%
\SNIP{Hybrids-Paper-Statements:thm:sri-empty-ev1-1}{%
\isa{{\isasymlbrakk}\isafree{E}\ {\isacharequal}{\kern0pt}\ {\isacharbraceleft}{\kern0pt}{\isacharbraceright}{\kern0pt}{\isacharsemicolon}{\kern0pt}\ \isaconst{sri{\isacharunderscore}{\kern0pt}derives}\ {\isacharequal}{\kern0pt}\ \isaconst{derives}{\isacharsemicolon}{\kern0pt}\ \isaconst{rkh}\ \isavar{L}\ \isavar{Kp}\ \isavar{s}\ \isavar{t}\ \isavar{w}{\isasymrbrakk}\ {\isasymLongrightarrow}\ {\isasymexists}\isabound{w{\isacharprime}{\kern0pt}}{\isachardot}{\kern0pt}\ \isavar{w}\ {\isacharequal}{\kern0pt}\ \isaconst{rkhR}\ \isabound{w{\isacharprime}{\kern0pt}}\ {\isasymand}\ \isaconst{gsem{\isachardot}{\kern0pt}gwhev}\ \isaconst{derives}\ \isavar{s}\ \isavar{t}\ \isabound{w{\isacharprime}{\kern0pt}}\isasep\isanewline%
}%
\SNIP{Hybrids-Paper-Statements:thm:sri-empty-ev1-2}{%
{\isasymlbrakk}\isafree{E}\ {\isacharequal}{\kern0pt}\ {\isacharbraceleft}{\kern0pt}{\isacharbraceright}{\kern0pt}{\isacharsemicolon}{\kern0pt}\ \isaconst{sri{\isacharunderscore}{\kern0pt}derives}\ {\isacharequal}{\kern0pt}\ \isaconst{derives}{\isacharsemicolon}{\kern0pt}\ \isaconst{rko}\ \isavar{L}\ \isavar{Kp}\ \isavar{s}\ \isavar{t}\ \isavar{r}{\isasymrbrakk}\ {\isasymLongrightarrow}\ \isaconst{gsem{\isachardot}{\kern0pt}gwosr}\ \isaconst{derives}\ \isavar{s}\ \isavar{t}\ \isavar{r}}%
}%
\SNIP{Hybrids-Paper-Statements:thm:sri-empty-ev2-0}{%
\isakeywordONE{thm}\isamarkupfalse%
\ sri{\isacharunderscore}{\kern0pt}empty{\isacharunderscore}{\kern0pt}ev{\isadigit{2}}%
\isanewline%
}%
\SNIP{Hybrids-Paper-Statements:thm:sri-empty-ev2-1}{%
\isa{{\isasymlbrakk}\isaconst{sri{\isacharunderscore}{\kern0pt}derives}\ {\isacharequal}{\kern0pt}\ \isaconst{derives}{\isacharsemicolon}{\kern0pt}\ \isaconst{gsem{\isachardot}{\kern0pt}gwhev}\ \isaconst{derives}\ \isavar{s}\ \isavar{t}\ \isavar{w}{\isasymrbrakk}\ {\isasymLongrightarrow}\ \isaconst{rkh}\ \isavar{L}\ \isavar{Kp}\ \isavar{s}\ \isavar{t}\ {\isacharparenleft}{\kern0pt}\isaconst{rkhR}\ \isavar{w}{\isacharparenright}{\kern0pt}\isasep\isanewline%
}%
\SNIP{Hybrids-Paper-Statements:thm:sri-empty-ev2-2}{%
{\isasymlbrakk}\isaconst{sri{\isacharunderscore}{\kern0pt}derives}\ {\isacharequal}{\kern0pt}\ \isaconst{derives}{\isacharsemicolon}{\kern0pt}\ \isaconst{gsem{\isachardot}{\kern0pt}gwosr}\ \isaconst{derives}\ \isavar{s}\ \isavar{t}\ \isavar{r}{\isasymrbrakk}\ {\isasymLongrightarrow}\ \isaconst{rko}\ \isavar{L}\ \isavar{Kp}\ \isavar{s}\ \isavar{t}\ \isavar{r}}%
}%
\SNIP{Hybrids-Paper-Statements:thm:sri-empty-nind-0}{%
\isakeywordONE{thm}\isamarkupfalse%
\ sri{\isacharunderscore}{\kern0pt}empty{\isacharunderscore}{\kern0pt}nind%
\isanewline%
}%
\SNIP{Hybrids-Paper-Statements:thm:sri-empty-nind-1}{%
\isa{{\isasymlbrakk}\isafree{E}\ {\isacharequal}{\kern0pt}\ {\isacharbraceleft}{\kern0pt}{\isacharbraceright}{\kern0pt}{\isacharsemicolon}{\kern0pt}\ \isaconst{sri{\isacharunderscore}{\kern0pt}nind}\ \isavar{P}\ \isavar{{\isasymGamma}}\ \isavar{c}{\isasymrbrakk}\ {\isasymLongrightarrow}\ \isavar{P}\ {\isasymD}{\isasymlbrakk}\isavar{{\isasymGamma}}\ {\isasymturnstile}\ \isavar{c}{\isasymrbrakk}}%
}%
\SNIP{Hybrids-Paper-Statements:thm:sri-empty-wrows-0}{%
\isakeywordONE{thm}\isamarkupfalse%
\ sri{\isacharunderscore}{\kern0pt}empty{\isacharunderscore}{\kern0pt}wrows%
\isanewline%
}%
\SNIP{Hybrids-Paper-Statements:thm:sri-empty-wrows-1}{%
\isa{{\isasymlbrakk}\isafree{E}\ {\isacharequal}{\kern0pt}\ {\isacharbraceleft}{\kern0pt}{\isacharbraceright}{\kern0pt}{\isacharsemicolon}{\kern0pt}\ \isaconst{sri{\isacharunderscore}{\kern0pt}wrows}\ \isavar{P}\ \isavar{{\isasymGamma}}\ \isavar{c}{\isasymrbrakk}\ {\isasymLongrightarrow}\ \isavar{P}\ {\isasymD}{\isasymlbrakk}\isavar{{\isasymGamma}}\ {\isasymturnstile}\ \isavar{c}{\isasymrbrakk}}%
}%
\SNIP{Hybrids-Paper-Statements:thm:sri-ent1-0}{%
\isakeywordONE{thm}\isamarkupfalse%
\ sri{\isacharunderscore}{\kern0pt}ent{\isadigit{1}}%
\isanewline%
}%
\SNIP{Hybrids-Paper-Statements:thm:sri-ent1-1}{%
\isa{{\isasymlbrakk}\isavar{{\isasymGamma}{\isadigit{1}}{\isachardot}{\kern0pt}{\isadigit{0}}}\ {\isasymturnstile}\ \isavar{c{\isadigit{1}}{\isachardot}{\kern0pt}{\isadigit{0}}}{\isacharsemicolon}{\kern0pt}\ {\isasymAnd}\isabound{P}{\isachardot}{\kern0pt}\ \isabound{P}\ {\isasymC}{\isasymlbrakk}\isavar{{\isasymGamma}{\isadigit{1}}{\isachardot}{\kern0pt}{\isadigit{0}}}\ {\isasymturnstile}\ \isavar{c{\isadigit{1}}{\isachardot}{\kern0pt}{\isadigit{0}}}{\isasymrbrakk}\ {\isasymLongrightarrow}\ \isaconst{sri{\isacharunderscore}{\kern0pt}derives}\ \isabound{P}\ \isavar{{\isasymGamma}}\ \isavar{c}{\isasymrbrakk}\ {\isasymLongrightarrow}\ \isavar{{\isasymGamma}}\ {\isasymturnstile}\ \isavar{c}}%
}%
\SNIP{Hybrids-Paper-Statements:thm:sri-ent2-0}{%
\isakeywordONE{thm}\isamarkupfalse%
\ sri{\isacharunderscore}{\kern0pt}ent{\isadigit{2}}%
\isanewline%
}%
\SNIP{Hybrids-Paper-Statements:thm:sri-ent2-1}{%
\isa{{\isasymlbrakk}\isavar{{\isasymGamma}{\isadigit{1}}{\isachardot}{\kern0pt}{\isadigit{0}}}\ {\isasymturnstile}\ \isavar{c{\isadigit{1}}{\isachardot}{\kern0pt}{\isadigit{0}}}{\isacharsemicolon}{\kern0pt}\ \isavar{{\isasymGamma}{\isadigit{2}}{\isachardot}{\kern0pt}{\isadigit{0}}}\ {\isasymturnstile}\ \isavar{c{\isadigit{2}}{\isachardot}{\kern0pt}{\isadigit{0}}}{\isacharsemicolon}{\kern0pt}\ {\isasymAnd}\isabound{P}{\isachardot}{\kern0pt}\ {\isasymlbrakk}\isabound{P}\ {\isasymC}{\isasymlbrakk}\isavar{{\isasymGamma}{\isadigit{1}}{\isachardot}{\kern0pt}{\isadigit{0}}}\ {\isasymturnstile}\ \isavar{c{\isadigit{1}}{\isachardot}{\kern0pt}{\isadigit{0}}}{\isasymrbrakk}{\isacharsemicolon}{\kern0pt}\ \isabound{P}\ {\isasymC}{\isasymlbrakk}\isavar{{\isasymGamma}{\isadigit{2}}{\isachardot}{\kern0pt}{\isadigit{0}}}\ {\isasymturnstile}\ \isavar{c{\isadigit{2}}{\isachardot}{\kern0pt}{\isadigit{0}}}{\isasymrbrakk}{\isasymrbrakk}\ {\isasymLongrightarrow}\ \isaconst{sri{\isacharunderscore}{\kern0pt}derives}\ \isabound{P}\ \isavar{{\isasymGamma}}\ \isavar{c}{\isasymrbrakk}\ {\isasymLongrightarrow}\ \isavar{{\isasymGamma}}\ {\isasymturnstile}\ \isavar{c}}%
}%
\SNIP{Hybrids-Paper-Statements:thm:sri-ent3-0}{%
\isakeywordONE{thm}\isamarkupfalse%
\ sri{\isacharunderscore}{\kern0pt}ent{\isadigit{3}}%
\isanewline%
}%
\SNIP{Hybrids-Paper-Statements:thm:sri-ent3-1}{%
\isa{{\isasymlbrakk}\isavar{{\isasymGamma}{\isadigit{1}}{\isachardot}{\kern0pt}{\isadigit{0}}}\ {\isasymturnstile}\ \isavar{c{\isadigit{1}}{\isachardot}{\kern0pt}{\isadigit{0}}}{\isacharsemicolon}{\kern0pt}\ \isavar{{\isasymGamma}{\isadigit{2}}{\isachardot}{\kern0pt}{\isadigit{0}}}\ {\isasymturnstile}\ \isavar{c{\isadigit{2}}{\isachardot}{\kern0pt}{\isadigit{0}}}{\isacharsemicolon}{\kern0pt}\ \isavar{{\isasymGamma}{\isadigit{3}}{\isachardot}{\kern0pt}{\isadigit{0}}}\ {\isasymturnstile}\ \isavar{c{\isadigit{3}}{\isachardot}{\kern0pt}{\isadigit{0}}}{\isacharsemicolon}{\kern0pt}\ {\isasymAnd}\isabound{P}{\isachardot}{\kern0pt}\ {\isasymlbrakk}\isabound{P}\ {\isasymC}{\isasymlbrakk}\isavar{{\isasymGamma}{\isadigit{1}}{\isachardot}{\kern0pt}{\isadigit{0}}}\ {\isasymturnstile}\ \isavar{c{\isadigit{1}}{\isachardot}{\kern0pt}{\isadigit{0}}}{\isasymrbrakk}{\isacharsemicolon}{\kern0pt}\ \isabound{P}\ {\isasymC}{\isasymlbrakk}\isavar{{\isasymGamma}{\isadigit{2}}{\isachardot}{\kern0pt}{\isadigit{0}}}\ {\isasymturnstile}\ \isavar{c{\isadigit{2}}{\isachardot}{\kern0pt}{\isadigit{0}}}{\isasymrbrakk}{\isacharsemicolon}{\kern0pt}\ \isabound{P}\ {\isasymC}{\isasymlbrakk}\isavar{{\isasymGamma}{\isadigit{3}}{\isachardot}{\kern0pt}{\isadigit{0}}}\ {\isasymturnstile}\ \isavar{c{\isadigit{3}}{\isachardot}{\kern0pt}{\isadigit{0}}}{\isasymrbrakk}{\isasymrbrakk}\ {\isasymLongrightarrow}\ \isaconst{sri{\isacharunderscore}{\kern0pt}derives}\ \isabound{P}\ \isavar{{\isasymGamma}}\ \isavar{c}{\isasymrbrakk}\ {\isasymLongrightarrow}\ \isavar{{\isasymGamma}}\ {\isasymturnstile}\ \isavar{c}}%
}%
\SNIP{Hybrids-Paper-Statements:thm:sri-ent-wff-0}{%
\isakeywordONE{thm}\isamarkupfalse%
\ sri{\isacharunderscore}{\kern0pt}ent{\isacharunderscore}{\kern0pt}wff%
\isanewline%
}%
\SNIP{Hybrids-Paper-Statements:thm:sri-ent-wff-1}{%
\isa{\isavar{{\isasymGamma}}\ {\isasymturnstile}\ \isavar{c}\ {\isasymLongrightarrow}\ \isaconst{wftx}\ \isafree{E}\ \isavar{c}}%
}%
\SNIP{Hybrids-Paper-Statements:thm:sri-eq-spine-R3-0}{%
\isakeywordONE{thm}\isamarkupfalse%
\ sri{\isacharunderscore}{\kern0pt}eq{\isacharunderscore}{\kern0pt}spine{\isacharunderscore}{\kern0pt}R{\isadigit{3}}%
\isanewline%
}%
\SNIP{Hybrids-Paper-Statements:thm:sri-eq-spine-R3-1}{%
\isa{{\isasymlbrakk}{\isasymemptyset}\ {\isasymturnstile}\ \isavar{m}\ \isactrlbold {\isacharequal}{\kern0pt}\ \isavar{x}{\isacharsemicolon}{\kern0pt}\ {\isasymemptyset}\ {\isasymturnstile}\ \isaconst{app{\isacharunderscore}{\kern0pt}spine}\ {\isacharparenleft}{\kern0pt}\isactrlbold R\ \isactrlbold {\isasymcdot}\ \isavar{g}\ \isactrlbold {\isasymcdot}\ \isavar{h}\ \isactrlbold {\isasymcdot}\ \isavar{x}{\isacharparenright}{\kern0pt}\ \isavar{us}\ \isactrlbold {\isacharequal}{\kern0pt}\ \isactrlbold n\isavar{r}{\isacharsemicolon}{\kern0pt}\ \isaconst{wftx}\ \isafree{E}\ \isavar{g}{\isacharsemicolon}{\kern0pt}\ \isaconst{wftx}\ \isafree{E}\ \isavar{h}{\isacharsemicolon}{\kern0pt}\ {\isasymforall}\isabound{u}{\isasymin}\isaconst{set}\ \isavar{us}{\isachardot}{\kern0pt}\ \isaconst{wftx}\ \isafree{E}\ \isabound{u}{\isasymrbrakk}\ {\isasymLongrightarrow}\ {\isasymemptyset}\ {\isasymturnstile}\ \isaconst{app{\isacharunderscore}{\kern0pt}spine}\ {\isacharparenleft}{\kern0pt}\isactrlbold R\ \isactrlbold {\isasymcdot}\ \isavar{g}\ \isactrlbold {\isasymcdot}\ \isavar{h}\ \isactrlbold {\isasymcdot}\ \isavar{m}{\isacharparenright}{\kern0pt}\ \isavar{us}\ \isactrlbold {\isacharequal}{\kern0pt}\ \isactrlbold n\isavar{r}}%
}%
\SNIP{Hybrids-Paper-Statements:thm:sri-hokD-0}{%
\isakeywordONE{thm}\isamarkupfalse%
\ sri{\isacharunderscore}{\kern0pt}hokD%
\isanewline%
}%
\SNIP{Hybrids-Paper-Statements:thm:sri-hokD-1}{%
\isa{{\isasymlbrakk}\isaconst{sri{\isacharunderscore}{\kern0pt}hok}\ \isavar{t}\ \isavar{w}{\isacharsemicolon}{\kern0pt}\ {\isasymforall}\isabound{u}{\isasymin}\isaconst{set}\ \isavar{us}{\isachardot}{\kern0pt}\ \isaconst{wftx}\ \isafree{E}\ \isabound{u}{\isacharsemicolon}{\kern0pt}\ {\isasymemptyset}\ {\isasymturnstile}\ \isaconst{app{\isacharunderscore}{\kern0pt}spine}\ {\isacharparenleft}{\kern0pt}\isaconst{kd{\isacharunderscore}{\kern0pt}canon}\ \isavar{w}{\isacharparenright}{\kern0pt}\ \isavar{us}\ \isactrlbold {\isacharequal}{\kern0pt}\ \isactrlbold n\isavar{m}{\isasymrbrakk}\ {\isasymLongrightarrow}\ {\isasymemptyset}\ {\isasymturnstile}\ \isaconst{app{\isacharunderscore}{\kern0pt}spine}\ \isavar{t}\ \isavar{us}\ \isactrlbold {\isacharequal}{\kern0pt}\ \isactrlbold n\isavar{m}}%
}%
\SNIP{Hybrids-Paper-Statements:thm:grk-cfix-elim-0}{%
\isakeywordONE{thm}\isamarkupfalse%
\ grk{\isacharunderscore}{\kern0pt}cfix{\isacharunderscore}{\kern0pt}elim%
\isanewline%
}%
\SNIP{Hybrids-Paper-Statements:thm:grk-cfix-elim-1}{%
\isa{\isavar{k}\ {\isasymin}\ \isafree{E}\ {\isasymLongrightarrow}\ \isafree{ante}\ \isavar{k}\ {\isacharparenleft}{\kern0pt}\isaconst{replicate}\ {\isacharparenleft}{\kern0pt}\isafree{ar}\ \isavar{k}{\isacharparenright}{\kern0pt}\ {\isacharparenleft}{\kern0pt}\isaconst{grk{\isacharunderscore}{\kern0pt}cfix}\ \isavar{k}{\isacharparenright}{\kern0pt}{\isacharparenright}{\kern0pt}\ {\isasymtriangleright}\ \isaconst{grk{\isacharunderscore}{\kern0pt}cfix}\ \isavar{k}\ {\isasymtriangleright}\ \isavar{{\isasymGamma}}\ {\isasymturnstile}\ \isactrlbold {\isadigit{0}}\ \isactrlbold {\isacharequal}{\kern0pt}\ \isactrlbold n{\isadigit{1}}}%
}%
\SNIP{Hybrids-Paper-Statements:thm:grk-cfix-no-value-0}{%
\isakeywordONE{thm}\isamarkupfalse%
\ grk{\isacharunderscore}{\kern0pt}cfix{\isacharunderscore}{\kern0pt}no{\isacharunderscore}{\kern0pt}value%
\isanewline%
}%
\SNIP{Hybrids-Paper-Statements:thm:grk-cfix-no-value-1}{%
\isa{{\isasymlbrakk}\isavar{k}\ {\isasymin}\ \isafree{E}{\isacharsemicolon}{\kern0pt}\ {\isadigit{0}}\ {\isacharless}{\kern0pt}\ \isafree{ar}\ \isavar{k}{\isasymrbrakk}\ {\isasymLongrightarrow}\ {\isasymnot}\ \isaconst{rko}\ \isavar{L}\ \isavar{Kp}\ \isavar{s}\ {\isacharparenleft}{\kern0pt}\isaconst{grk{\isacharunderscore}{\kern0pt}cfix}\ \isavar{k}{\isacharparenright}{\kern0pt}\ \isavar{r}}%
}%
\SNIP{Hybrids-Paper-Statements:thm:sri-hstep-rev-0}{%
\isakeywordONE{thm}\isamarkupfalse%
\ sri{\isacharunderscore}{\kern0pt}hstep{\isacharunderscore}{\kern0pt}rev%
\isanewline%
}%
\SNIP{Hybrids-Paper-Statements:thm:sri-hstep-rev-1}{%
\isa{\isaconst{hstepx}\ \isafree{E}\ \isavar{c}\ \isavar{c{\isacharprime}{\kern0pt}}\ {\isasymLongrightarrow}\ {\isacharparenleft}{\kern0pt}{\isasymforall}\isabound{s}\ \isabound{r}{\isachardot}{\kern0pt}\ \isaconst{rko}\ \isavar{L}\ \isavar{Kp}\ \isabound{s}\ \isavar{c}\ \isabound{r}\ {\isasymlongrightarrow}\ {\isacharparenleft}{\kern0pt}{\isasymexists}\isabound{s{\isadigit{2}}}{\isachardot}{\kern0pt}\ \isaconst{rko}\ \isavar{L}\ \isavar{Kp}\ \isabound{s{\isadigit{2}}}\ \isavar{c{\isacharprime}{\kern0pt}}\ \isabound{r}{\isacharparenright}{\kern0pt}{\isacharparenright}{\kern0pt}\ {\isasymand}\ {\isacharparenleft}{\kern0pt}{\isasymforall}\isabound{s}\ \isabound{w}{\isachardot}{\kern0pt}\ \isaconst{rkh}\ \isavar{L}\ \isavar{Kp}\ \isabound{s}\ \isavar{c}\ \isabound{w}\ {\isasymlongrightarrow}\ {\isacharparenleft}{\kern0pt}{\isasymexists}\isabound{s{\isadigit{2}}}{\isachardot}{\kern0pt}\ \isaconst{rkh}\ \isavar{L}\ \isavar{Kp}\ \isabound{s{\isadigit{2}}}\ \isavar{c{\isacharprime}{\kern0pt}}\ \isabound{w}{\isacharparenright}{\kern0pt}{\isacharparenright}{\kern0pt}}%
}%
\SNIP{Hybrids-Paper-Statements:thm:sri-hstep-rev-rko-0}{%
\isakeywordONE{thm}\isamarkupfalse%
\ sri{\isacharunderscore}{\kern0pt}hstep{\isacharunderscore}{\kern0pt}rev{\isacharunderscore}{\kern0pt}rko%
\isanewline%
}%
\SNIP{Hybrids-Paper-Statements:thm:sri-hstep-rev-rko-1}{%
\isa{{\isasymlbrakk}\isaconst{hstepx}\ \isafree{E}\ \isavar{c}\ \isavar{c{\isacharprime}{\kern0pt}}{\isacharsemicolon}{\kern0pt}\ \isaconst{rko}\ \isavar{L}\ \isavar{Kp}\ \isavar{s}\ \isavar{c}\ \isavar{r}{\isasymrbrakk}\ {\isasymLongrightarrow}\ {\isasymexists}\isabound{s{\isadigit{2}}}{\isachardot}{\kern0pt}\ \isaconst{rko}\ \isavar{L}\ \isavar{Kp}\ \isabound{s{\isadigit{2}}}\ \isavar{c{\isacharprime}{\kern0pt}}\ \isavar{r}}%
}%
\SNIP{Hybrids-Paper-Statements:thm:sri-hstep-sim-0}{%
\isakeywordONE{thm}\isamarkupfalse%
\ sri{\isacharunderscore}{\kern0pt}hstep{\isacharunderscore}{\kern0pt}sim%
\isanewline%
}%
\SNIP{Hybrids-Paper-Statements:thm:sri-hstep-sim-1}{%
\isa{\isaconst{hstepx}\ \isafree{E}\ \isavar{c}\ \isavar{c{\isacharprime}{\kern0pt}}\ {\isasymLongrightarrow}\ {\isacharparenleft}{\kern0pt}{\isasymforall}\isabound{s}\ \isabound{r}{\isachardot}{\kern0pt}\ \isaconst{rko}\ \isavar{L}\ \isavar{Kp}\ \isabound{s}\ \isavar{c{\isacharprime}{\kern0pt}}\ \isabound{r}\ {\isasymlongrightarrow}\ {\isacharparenleft}{\kern0pt}{\isasymexists}\isabound{s{\isadigit{2}}}{\isachardot}{\kern0pt}\ \isaconst{rko}\ \isavar{L}\ \isavar{Kp}\ \isabound{s{\isadigit{2}}}\ \isavar{c}\ \isabound{r}{\isacharparenright}{\kern0pt}{\isacharparenright}{\kern0pt}\ {\isasymand}\ {\isacharparenleft}{\kern0pt}{\isasymforall}\isabound{s}\ \isabound{w}{\isachardot}{\kern0pt}\ \isaconst{rkh}\ \isavar{L}\ \isavar{Kp}\ \isabound{s}\ \isavar{c{\isacharprime}{\kern0pt}}\ \isabound{w}\ {\isasymlongrightarrow}\ {\isacharparenleft}{\kern0pt}{\isasymexists}\isabound{s{\isadigit{2}}}{\isachardot}{\kern0pt}\ \isaconst{rkh}\ \isavar{L}\ \isavar{Kp}\ \isabound{s{\isadigit{2}}}\ \isavar{c}\ \isabound{w}{\isacharparenright}{\kern0pt}{\isacharparenright}{\kern0pt}}%
}%
\SNIP{Hybrids-Paper-Statements:thm:sri-hstepx-subf-0}{%
\isakeywordONE{thm}\isamarkupfalse%
\ sri{\isacharunderscore}{\kern0pt}hstepx{\isacharunderscore}{\kern0pt}subf%
\isanewline%
}%
\SNIP{Hybrids-Paper-Statements:thm:sri-hstepx-subf-1}{%
\isa{{\isasymlbrakk}\isaconst{hstepx}\ \isafree{E}\ \isavar{c}\ \isavar{c{\isacharprime}{\kern0pt}}{\isacharsemicolon}{\kern0pt}\ {\isasymAnd}\isabound{v}{\isachardot}{\kern0pt}\ \isaconst{wftx}\ \isafree{E}\ {\isacharparenleft}{\kern0pt}\isavar{{\isasymsigma}}\ \isabound{v}{\isacharparenright}{\kern0pt}{\isasymrbrakk}\ {\isasymLongrightarrow}\ \isaconst{hstepx}\ \isafree{E}\ {\isacharparenleft}{\kern0pt}\isavar{{\isasymsigma}}\ {\isasymdownharpoonleft}\ \isavar{c}{\isacharparenright}{\kern0pt}\ {\isacharparenleft}{\kern0pt}\isavar{{\isasymsigma}}\ {\isasymdownharpoonleft}\ \isavar{c{\isacharprime}{\kern0pt}}{\isacharparenright}{\kern0pt}}%
}%
\SNIP{Hybrids-Paper-Statements:thm:sri-is-gcalc-sig-0}{%
\isakeywordONE{thm}\isamarkupfalse%
\ sri{\isacharunderscore}{\kern0pt}is{\isacharunderscore}{\kern0pt}gcalc{\isacharunderscore}{\kern0pt}sig%
\isanewline%
}%
\SNIP{Hybrids-Paper-Statements:thm:sri-is-gcalc-sig-1}{%
\isa{\isaconst{gcalc{\isacharunderscore}{\kern0pt}sig}\ {\isacharparenleft}{\kern0pt}\isaconst{wftx}\ \isafree{E}{\isacharparenright}{\kern0pt}\ {\isacharparenleft}{\kern0pt}\isaconst{hstepx}\ \isafree{E}{\isacharparenright}{\kern0pt}\ {\isacharparenleft}{\kern0pt}{\isasymturnstile}{\isacharparenright}{\kern0pt}}%
}%
\SNIP{Hybrids-Paper-Statements:thm:sri-lev-ex-0}{%
\isakeywordONE{thm}\isamarkupfalse%
\ sri{\isacharunderscore}{\kern0pt}lev{\isacharunderscore}{\kern0pt}ex%
\isanewline%
}%
\SNIP{Hybrids-Paper-Statements:thm:sri-lev-ex-1}{%
\isa{\isaconst{sri{\isacharunderscore}{\kern0pt}node}\ \isavar{r}\ \isavar{{\isasympsi}}\ \isavar{k}\ \isavar{ns}\ {\isasymLongrightarrow}\ {\isasymexists}\isabound{k{\isadigit{0}}}\ \isabound{ns{\isadigit{0}}}{\isachardot}{\kern0pt}\ \isaconst{sri{\isacharunderscore}{\kern0pt}node}\ \isavar{r}\ \isavar{{\isasympsi}}\ \isabound{k{\isadigit{0}}}\ \isabound{ns{\isadigit{0}}}\ {\isasymand}\ \isaconst{sri{\isacharunderscore}{\kern0pt}sv}\ \isabound{k{\isadigit{0}}}\ \isabound{ns{\isadigit{0}}}\ {\isacharequal}{\kern0pt}\ \isaconst{sri{\isacharunderscore}{\kern0pt}lev}\ \isavar{r}\ \isavar{{\isasympsi}}}%
}%
\SNIP{Hybrids-Paper-Statements:thm:sri-lev-le-0}{%
\isakeywordONE{thm}\isamarkupfalse%
\ sri{\isacharunderscore}{\kern0pt}lev{\isacharunderscore}{\kern0pt}le%
\isanewline%
}%
\SNIP{Hybrids-Paper-Statements:thm:sri-lev-le-1}{%
\isa{{\isasymlbrakk}\isaconst{sri{\isacharunderscore}{\kern0pt}node}\ \isavar{r}\ \isavar{{\isasympsi}}\ \isavar{k}\ \isavar{ns}{\isacharsemicolon}{\kern0pt}\ \isaconst{sri{\isacharunderscore}{\kern0pt}sv}\ \isavar{k}\ \isavar{ns}\ {\isasymin}\ \isaconst{sri{\isacharunderscore}{\kern0pt}accs}\ \isavar{r}{\isasymrbrakk}\ {\isasymLongrightarrow}\ {\isasymnot}\ \isafree{slt}\ \isavar{r}\ {\isacharparenleft}{\kern0pt}\isaconst{sri{\isacharunderscore}{\kern0pt}sv}\ \isavar{k}\ \isavar{ns}{\isacharparenright}{\kern0pt}\ {\isacharparenleft}{\kern0pt}\isaconst{sri{\isacharunderscore}{\kern0pt}lev}\ \isavar{r}\ \isavar{{\isasympsi}}{\isacharparenright}{\kern0pt}}%
}%
\SNIP{Hybrids-Paper-Statements:thm:sri-ltT-val-0}{%
\isakeywordONE{thm}\isamarkupfalse%
\ sri{\isacharunderscore}{\kern0pt}ltT{\isacharunderscore}{\kern0pt}val%
\isanewline%
}%
\SNIP{Hybrids-Paper-Statements:thm:sri-ltT-val-1}{%
\isa{{\isasymexists}\isabound{s}{\isachardot}{\kern0pt}\ \isaconst{rko}\ \isavar{L}\ \isavar{Kp}\ \isabound{s}\ {\isacharparenleft}{\kern0pt}\isaconst{sri{\isacharunderscore}{\kern0pt}ltT}\ {\isacharparenleft}{\kern0pt}\isactrlbold n\isavar{a}{\isacharparenright}{\kern0pt}\ {\isacharparenleft}{\kern0pt}\isactrlbold n\isavar{b}{\isacharparenright}{\kern0pt}{\isacharparenright}{\kern0pt}\ {\isasymlbrace}\isavar{a}\ {\isacharless}{\kern0pt}\ \isavar{b}{\isasymrbrace}}%
}%
\SNIP{Hybrids-Paper-Statements:thm:sri-lvl-up-0}{%
\isakeywordONE{thm}\isamarkupfalse%
\ sri{\isacharunderscore}{\kern0pt}lvl{\isacharunderscore}{\kern0pt}up%
\isanewline%
}%
\SNIP{Hybrids-Paper-Statements:thm:sri-lvl-up-1}{%
\isa{\isaconst{sri{\isacharunderscore}{\kern0pt}L}\ {\isacharparenleft}{\kern0pt}\isafree{lv}\ \isavar{k}{\isacharparenright}{\kern0pt}\ \isavar{{\isasymphi}}\ {\isasymLongrightarrow}\ {\isasymexists}\isabound{s}{\isachardot}{\kern0pt}\ \isaconst{rkT}\ \isabound{s}\ \isavar{{\isasymphi}}\ {\isasymlbrace}\isaconst{True}{\isasymrbrace}}%
}%
\SNIP{Hybrids-Paper-Statements:thm:sri-ne-transport-0}{%
\isakeywordONE{thm}\isamarkupfalse%
\ sri{\isacharunderscore}{\kern0pt}ne{\isacharunderscore}{\kern0pt}transport%
\isanewline%
}%
\SNIP{Hybrids-Paper-Statements:thm:sri-ne-transport-1}{%
\isa{{\isasymlbrakk}\isavar{{\isasymGamma}}\ {\isasymturnstile}\ \isavar{a}\ \isactrlbold {\isacharequal}{\kern0pt}\ \isactrlbold n\isavar{j}{\isacharsemicolon}{\kern0pt}\ \isavar{{\isasymGamma}}\ {\isasymturnstile}\ \isavar{b}\ \isactrlbold {\isacharequal}{\kern0pt}\ \isactrlbold n\isavar{k}{\isacharsemicolon}{\kern0pt}\ \isavar{j}\ {\isasymnoteq}\ \isavar{k}{\isacharsemicolon}{\kern0pt}\ \isaconst{wftx}\ \isafree{E}\ \isavar{a}{\isacharsemicolon}{\kern0pt}\ \isaconst{wftx}\ \isafree{E}\ \isavar{b}{\isasymrbrakk}\ {\isasymLongrightarrow}\ \isavar{{\isasymGamma}}\ {\isasymturnstile}\ \isavar{a}\ \isactrlbold {\isasymnoteq}\ \isavar{b}}%
}%
\SNIP{Hybrids-Paper-Statements:thm:sri-neq-not-false-0}{%
\isakeywordONE{thm}\isamarkupfalse%
\ sri{\isacharunderscore}{\kern0pt}neq{\isacharunderscore}{\kern0pt}not{\isacharunderscore}{\kern0pt}false%
\isanewline%
}%
\SNIP{Hybrids-Paper-Statements:thm:sri-neq-not-false-1}{%
\isa{\isavar{m}\ {\isasymnoteq}\ \isavar{k}\ {\isasymLongrightarrow}\ {\isasymnot}\ \isaconst{rko}\ \isavar{L}\ \isavar{Kp}\ \isavar{s}\ {\isacharparenleft}{\kern0pt}\isactrlbold {\isasymnot}\isactrlbold n\isavar{m}\ \isactrlbold {\isacharequal}{\kern0pt}\ \isactrlbold n\isavar{k}{\isacharparenright}{\kern0pt}\ {\isasymlbrace}\isaconst{False}{\isasymrbrace}}%
}%
\SNIP{Hybrids-Paper-Statements:thm:sri-neq-val-0}{%
\isakeywordONE{thm}\isamarkupfalse%
\ sri{\isacharunderscore}{\kern0pt}neq{\isacharunderscore}{\kern0pt}val%
\isanewline%
}%
\SNIP{Hybrids-Paper-Statements:thm:sri-neq-val-1}{%
\isa{\isavar{m}\ {\isasymnoteq}\ \isavar{k}\ {\isasymLongrightarrow}\ {\isasymexists}\isabound{s}{\isachardot}{\kern0pt}\ \isaconst{rko}\ \isavar{L}\ \isavar{Kp}\ \isabound{s}\ {\isacharparenleft}{\kern0pt}\isactrlbold {\isasymnot}\isactrlbold n\isavar{m}\ \isactrlbold {\isacharequal}{\kern0pt}\ \isactrlbold n\isavar{k}{\isacharparenright}{\kern0pt}\ {\isasymlbrace}\isaconst{True}{\isasymrbrace}}%
}%
\SNIP{Hybrids-Paper-Statements:thm:sri-num-ne-0}{%
\isakeywordONE{thm}\isamarkupfalse%
\ sri{\isacharunderscore}{\kern0pt}num{\isacharunderscore}{\kern0pt}ne%
\isanewline%
}%
\SNIP{Hybrids-Paper-Statements:thm:sri-num-ne-1}{%
\isa{\isavar{j}\ {\isasymnoteq}\ \isavar{k}\ {\isasymLongrightarrow}\ \isavar{{\isasymGamma}}\ {\isasymturnstile}\ \isactrlbold n\isavar{j}\ \isactrlbold {\isasymnoteq}\ \isactrlbold n\isavar{k}}%
}%
\SNIP{Hybrids-Paper-Statements:thm:sri-ri-value-0}{%
\isakeywordONE{thm}\isamarkupfalse%
\ sri{\isacharunderscore}{\kern0pt}ri{\isacharunderscore}{\kern0pt}value%
\isanewline%
}%
\SNIP{Hybrids-Paper-Statements:thm:sri-ri-value-1}{%
\isa{{\isasymlbrakk}\isavar{k}\ {\isasymin}\ \isafree{E}{\isacharsemicolon}{\kern0pt}\ \isaconst{rko}\ \isavar{L}\ \isavar{Kp}\ \isavar{s}\ {\isacharparenleft}{\kern0pt}\isaconst{sri{\isacharunderscore}{\kern0pt}F}\ \isavar{k}\ \isavar{ts}\ \isavar{b}{\isacharparenright}{\kern0pt}\ \isavar{r}{\isasymrbrakk}\ {\isasymLongrightarrow}\ \isavar{r}\ {\isacharequal}{\kern0pt}\ {\isasymlbrace}\isaconst{True}{\isasymrbrace}}%
}%
\SNIP{Hybrids-Paper-Statements:thm:sri-s-nat-ind-sig-0}{%
\isakeywordONE{thm}\isamarkupfalse%
\ sri{\isacharunderscore}{\kern0pt}s{\isacharunderscore}{\kern0pt}nat{\isacharunderscore}{\kern0pt}ind{\isacharunderscore}{\kern0pt}sig%
\isanewline%
}%
\SNIP{Hybrids-Paper-Statements:thm:sri-s-nat-ind-sig-1}{%
\isa{{\isasymlbrakk}\isavar{{\isasymGamma}}\ {\isasymturnstile}\ {\isacharbrackleft}{\kern0pt}\isavar{i}{\isasymZpinj}\isactrlbold {\isadigit{0}}{\isacharbrackright}{\kern0pt}\isavar{c}{\isacharsemicolon}{\kern0pt}\ \isaconst{trmVar}\ \isavar{i}\ \isactrlbold N\ {\isasymtriangleright}\ \isavar{c}\ {\isasymtriangleright}\ \isavar{{\isasymGamma}}\ {\isasymturnstile}\ {\isacharbrackleft}{\kern0pt}\isavar{i}{\isasymZpinj}\isactrlbold S\ \isaconst{trmVar}\ \isavar{i}{\isacharbrackright}{\kern0pt}\isavar{c}{\isacharsemicolon}{\kern0pt}\ \isavar{{\isasymGamma}}\ {\isasymturnstile}\ \isavar{a}\ \isactrlbold N{\isacharsemicolon}{\kern0pt}\ \isaconst{wftx}\ \isafree{E}\ \isavar{c}{\isacharsemicolon}{\kern0pt}\ {\isasymnot}\ \isaconst{free}\ \isavar{i}\ \isavar{{\isasymGamma}}{\isasymrbrakk}\ {\isasymLongrightarrow}\ \isavar{{\isasymGamma}}\ {\isasymturnstile}\ {\isacharbrackleft}{\kern0pt}\isavar{i}{\isasymZpinj}\isavar{a}{\isacharbrackright}{\kern0pt}\isavar{c}}%
}%
\SNIP{Hybrids-Paper-Statements:thm:sri-s-not-allE-0}{%
\isakeywordONE{thm}\isamarkupfalse%
\ sri{\isacharunderscore}{\kern0pt}s{\isacharunderscore}{\kern0pt}not{\isacharunderscore}{\kern0pt}allE%
\isanewline%
}%
\SNIP{Hybrids-Paper-Statements:thm:sri-s-not-allE-1}{%
\isa{{\isasymlbrakk}\isavar{{\isasymGamma}}\ {\isasymturnstile}\ \isactrlbold {\isasymnot}\isactrlbold A\ \isactrlbold {\isasymcdot}\ \isavar{f}{\isacharsemicolon}{\kern0pt}\ \isactrlbold v\isactrlsub {\isadigit{0}}\ \isactrlbold N\ {\isasymtriangleright}\ \isactrlbold {\isasymnot}{\isacharparenleft}{\kern0pt}{\isasymupharpoonleft}\isavar{f}{\isacharparenright}{\kern0pt}\ \isactrlbold {\isasymcdot}\ \isactrlbold v\isactrlsub {\isadigit{0}}\ {\isasymtriangleright}\ {\isasymupharpoonleft}\isavar{{\isasymGamma}}\ {\isasymturnstile}\ {\isasymupharpoonleft}\isavar{c}{\isasymrbrakk}\ {\isasymLongrightarrow}\ \isavar{{\isasymGamma}}\ {\isasymturnstile}\ \isavar{c}}%
}%
\SNIP{Hybrids-Paper-Statements:thm:sri-s-sub1-0}{%
\isakeywordONE{thm}\isamarkupfalse%
\ sri{\isacharunderscore}{\kern0pt}s{\isacharunderscore}{\kern0pt}sub{\isadigit{1}}%
\isanewline%
}%
\SNIP{Hybrids-Paper-Statements:thm:sri-s-sub1-1}{%
\isa{{\isasymlbrakk}\isavar{{\isasymGamma}}\ {\isasymturnstile}\ \isavar{c}{\isacharsemicolon}{\kern0pt}\ \isaconst{wfcW}\ {\isacharparenleft}{\kern0pt}\isaconst{wftx}\ \isafree{E}{\isacharparenright}{\kern0pt}\ \isavar{{\isasymGamma}}{\isacharsemicolon}{\kern0pt}\ \isaconst{wftx}\ \isafree{E}\ \isavar{s}{\isasymrbrakk}\ {\isasymLongrightarrow}\ {\isacharbrackleft}{\kern0pt}\isavar{v}{\isasymZpinj}\isavar{s}{\isacharbrackright}{\kern0pt}\isavar{{\isasymGamma}}\ {\isasymturnstile}\ {\isacharbrackleft}{\kern0pt}\isavar{v}{\isasymZpinj}\isavar{s}{\isacharbrackright}{\kern0pt}\isavar{c}}%
}%
\SNIP{Hybrids-Paper-Statements:thm:sri-spine-no-hstep-0}{%
\isakeywordONE{thm}\isamarkupfalse%
\ sri{\isacharunderscore}{\kern0pt}spine{\isacharunderscore}{\kern0pt}no{\isacharunderscore}{\kern0pt}hstep%
\isanewline%
}%
\SNIP{Hybrids-Paper-Statements:thm:sri-spine-no-hstep-1}{%
\isa{{\isasymlbrakk}\isavar{k}\ {\isasymin}\ \isafree{E}{\isacharsemicolon}{\kern0pt}\ \isaconst{hstepx}\ \isafree{E}\ \isavar{c}\ \isavar{c{\isacharprime}{\kern0pt}}{\isasymrbrakk}\ {\isasymLongrightarrow}\ \isavar{c}\ {\isasymnoteq}\ \isaconst{app{\isacharunderscore}{\kern0pt}spine}\ {\isacharparenleft}{\kern0pt}\isaconst{sri{\isacharunderscore}{\kern0pt}c}\ \isavar{k}{\isacharparenright}{\kern0pt}\ \isavar{ts}}%
}%
\SNIP{Hybrids-Paper-Statements:thm:sri-subf-0}{%
\isakeywordONE{thm}\isamarkupfalse%
\ sri{\isacharunderscore}{\kern0pt}subf%
\isanewline%
}%
\SNIP{Hybrids-Paper-Statements:thm:sri-subf-1}{%
\isa{\isaconst{rkh}\ \isavar{L}\ \isavar{Kp}\ \isavar{s}\ \isavar{t}\ \isavar{w}\ {\isasymLongrightarrow}\ {\isasymforall}\isabound{{\isasymsigma}}{\isachardot}{\kern0pt}\ \isaconst{sri{\isacharunderscore}{\kern0pt}ws}\ \isabound{{\isasymsigma}}\ {\isasymlongrightarrow}\ {\isacharparenleft}{\kern0pt}{\isasymexists}\isabound{s{\isadigit{2}}}{\isachardot}{\kern0pt}\ \isaconst{rkh}\ \isavar{L}\ \isavar{Kp}\ \isabound{s{\isadigit{2}}}\ {\isacharparenleft}{\kern0pt}\isabound{{\isasymsigma}}\ {\isasymdownharpoonleft}\ \isavar{t}{\isacharparenright}{\kern0pt}\ {\isacharparenleft}{\kern0pt}\isaconst{kdsubf}\ \isabound{{\isasymsigma}}\ \isavar{w}{\isacharparenright}{\kern0pt}{\isacharparenright}{\kern0pt}\isasep\isanewline%
}%
\SNIP{Hybrids-Paper-Statements:thm:sri-subf-2}{%
\isaconst{rko}\ \isavar{L}\ \isavar{Kp}\ \isavar{s}\ \isavar{t}\ \isavar{r}\ {\isasymLongrightarrow}\ {\isasymforall}\isabound{{\isasymsigma}}{\isachardot}{\kern0pt}\ \isaconst{sri{\isacharunderscore}{\kern0pt}ws}\ \isabound{{\isasymsigma}}\ {\isasymlongrightarrow}\ {\isacharparenleft}{\kern0pt}{\isasymexists}\isabound{s{\isadigit{2}}}{\isachardot}{\kern0pt}\ \isaconst{rko}\ \isavar{L}\ \isavar{Kp}\ \isabound{s{\isadigit{2}}}\ {\isacharparenleft}{\kern0pt}\isabound{{\isasymsigma}}\ {\isasymdownharpoonleft}\ \isavar{t}{\isacharparenright}{\kern0pt}\ \isavar{r}{\isacharparenright}{\kern0pt}}%
}%
\SNIP{Hybrids-Paper-Statements:thm:sri-tru-N-0}{%
\isakeywordONE{thm}\isamarkupfalse%
\ sri{\isacharunderscore}{\kern0pt}tru{\isacharunderscore}{\kern0pt}N%
\isanewline%
}%
\SNIP{Hybrids-Paper-Statements:thm:sri-tru-N-1}{%
\isa{{\isacharparenleft}{\kern0pt}{\isasymexists}\isabound{s}{\isachardot}{\kern0pt}\ \isaconst{rko}\ \isavar{L}\ \isavar{Kp}\ \isabound{s}\ {\isacharparenleft}{\kern0pt}\isavar{t}\ \isactrlbold N{\isacharparenright}{\kern0pt}\ {\isasymlbrace}\isaconst{True}{\isasymrbrace}{\isacharparenright}{\kern0pt}\ {\isacharequal}{\kern0pt}\ {\isacharparenleft}{\kern0pt}{\isasymexists}\isabound{s}\ \isabound{n}{\isachardot}{\kern0pt}\ \isaconst{rko}\ \isavar{L}\ \isavar{Kp}\ \isabound{s}\ \isavar{t}\ \isabound{n}{\isacharparenright}{\kern0pt}}%
}%
\SNIP{Hybrids-Paper-Statements:thm:sri-valid-all-0}{%
\isakeywordONE{thm}\isamarkupfalse%
\ sri{\isacharunderscore}{\kern0pt}valid{\isacharunderscore}{\kern0pt}all%
\isanewline%
}%
\SNIP{Hybrids-Paper-Statements:thm:sri-valid-all-1}{%
\isa{{\isasymforall}\isabound{j}{\isasymin}\isaconst{set}\ \isavar{Js}{\isachardot}{\kern0pt}\ \isaconst{fst}\ \isabound{j}\ {\isasymturnstile}\ \isaconst{snd}\ \isabound{j}\ {\isasymLongrightarrow}\ {\isasymexists}\isabound{P}{\isachardot}{\kern0pt}\ \isaconst{kS{\isachardot}{\kern0pt}valid}\ \isabound{P}\ {\isasymand}\ {\isacharparenleft}{\kern0pt}{\isasymforall}\isabound{j}{\isasymin}\isaconst{set}\ \isavar{Js}{\isachardot}{\kern0pt}\ \isabound{P}\ {\isasymC}{\isasymlbrakk}\isaconst{fst}\ \isabound{j}\ {\isasymturnstile}\ \isaconst{snd}\ \isabound{j}{\isasymrbrakk}{\isacharparenright}{\kern0pt}}%
}%
\SNIP{Hybrids-Paper-Statements:thm:sri-valid-rga-0}{%
\isakeywordONE{thm}\isamarkupfalse%
\ sri{\isacharunderscore}{\kern0pt}valid{\isacharunderscore}{\kern0pt}rga%
\isanewline%
}%
\SNIP{Hybrids-Paper-Statements:thm:sri-valid-rga-1}{%
\isa{\isaconst{valid}\ \isavar{P}\ {\isasymLongrightarrow}\ \isaconst{kS{\isachardot}{\kern0pt}valid}\ \isavar{P}}%
}%
\SNIP{Hybrids-Paper-Statements:thm:sri-valid-wff-0}{%
\isakeywordONE{thm}\isamarkupfalse%
\ sri{\isacharunderscore}{\kern0pt}valid{\isacharunderscore}{\kern0pt}wff%
\isanewline%
}%
\SNIP{Hybrids-Paper-Statements:thm:sri-valid-wff-1}{%
\isa{{\isasymlbrakk}\isaconst{kS{\isachardot}{\kern0pt}valid}\ \isavar{P}{\isacharsemicolon}{\kern0pt}\ \isavar{P}\ {\isasymC}{\isasymlbrakk}\isavar{{\isasymGamma}}\ {\isasymturnstile}\ \isavar{c}{\isasymrbrakk}{\isasymrbrakk}\ {\isasymLongrightarrow}\ \isaconst{wftx}\ \isafree{E}\ \isavar{c}}%
}%
\SNIP{Hybrids-Paper-Statements:thm:sri-vcr-imp-vcrs-star-0}{%
\isakeywordONE{thm}\isamarkupfalse%
\ sri{\isacharunderscore}{\kern0pt}vcr{\isacharunderscore}{\kern0pt}imp{\isacharunderscore}{\kern0pt}vcrs{\isacharunderscore}{\kern0pt}star%
\isanewline%
}%
\SNIP{Hybrids-Paper-Statements:thm:sri-vcr-imp-vcrs-star-1}{%
\isa{\isaconst{sri{\isacharunderscore}{\kern0pt}vcrd}\ \isavar{L}\ \isavar{Kp}\ \isavar{d}\ \isavar{Xs}\ \isavar{Ys}\ {\isasymLongrightarrow}\ {\isacharparenleft}{\kern0pt}\isaconst{sri{\isacharunderscore}{\kern0pt}vcrsd}\ \isavar{L}\ \isavar{Kp}\ \isavar{d}{\isacharparenright}{\kern0pt}\isactrlsup {\isacharasterisk}{\kern0pt}\isactrlsup {\isacharasterisk}{\kern0pt}\ \isavar{Xs}\ \isavar{Ys}}%
}%
\SNIP{Hybrids-Paper-Statements:thm:sri-vcr-subf1-0}{%
\isakeywordONE{thm}\isamarkupfalse%
\ sri{\isacharunderscore}{\kern0pt}vcr{\isacharunderscore}{\kern0pt}subf{\isadigit{1}}%
\isanewline%
}%
\SNIP{Hybrids-Paper-Statements:thm:sri-vcr-subf1-1}{%
\isa{{\isacharparenleft}{\kern0pt}{\isasymAnd}\isabound{v}{\isachardot}{\kern0pt}\ \isaconst{sri{\isacharunderscore}{\kern0pt}vcr}\ \isavar{L}\ \isavar{Kp}\ {\isacharparenleft}{\kern0pt}\isavar{{\isasymsigma}}\ \isabound{v}{\isacharparenright}{\kern0pt}\ {\isacharparenleft}{\kern0pt}\isavar{{\isasymsigma}{\isacharprime}{\kern0pt}}\ \isabound{v}{\isacharparenright}{\kern0pt}{\isacharparenright}{\kern0pt}\ {\isasymLongrightarrow}\ \isaconst{sri{\isacharunderscore}{\kern0pt}vcr}\ \isavar{L}\ \isavar{Kp}\ {\isacharparenleft}{\kern0pt}\isavar{{\isasymsigma}}\ {\isasymdownharpoonleft}\ \isavar{p}{\isacharparenright}{\kern0pt}\ {\isacharparenleft}{\kern0pt}\isavar{{\isasymsigma}{\isacharprime}{\kern0pt}}\ {\isasymdownharpoonleft}\ \isavar{p}{\isacharparenright}{\kern0pt}}%
}%
\SNIP{Hybrids-Paper-Statements:thm:sri-vcrd-val-0}{%
\isakeywordONE{thm}\isamarkupfalse%
\ sri{\isacharunderscore}{\kern0pt}vcrd{\isacharunderscore}{\kern0pt}val%
\isanewline%
}%
\SNIP{Hybrids-Paper-Statements:thm:sri-vcrd-val-1}{%
\isa{{\isasymlbrakk}\isaconst{wftx}\ \isafree{E}\ \isavar{Xs}{\isacharsemicolon}{\kern0pt}\ \isaconst{wftx}\ \isafree{E}\ \isavar{Ys}{\isacharsemicolon}{\kern0pt}\ \isaconst{rko}\ \isavar{L}\ \isavar{Kp}\ \isavar{sx}\ \isavar{Xs}\ \isavar{n}{\isacharsemicolon}{\kern0pt}\ \isaconst{rko}\ \isavar{L}\ \isavar{Kp}\ \isavar{sy}\ \isavar{Ys}\ \isavar{n}{\isasymrbrakk}\ {\isasymLongrightarrow}\ \isaconst{sri{\isacharunderscore}{\kern0pt}vcrd}\ \isavar{L}\ \isavar{Kp}\ \isavar{d}\ {\isacharparenleft}{\kern0pt}\isaconst{trm{\isacharunderscore}{\kern0pt}lift}\ {\isadigit{0}}\ \isavar{d}\ \isavar{Xs}{\isacharparenright}{\kern0pt}\ {\isacharparenleft}{\kern0pt}\isaconst{trm{\isacharunderscore}{\kern0pt}lift}\ {\isadigit{0}}\ \isavar{d}\ \isavar{Ys}{\isacharparenright}{\kern0pt}}%
}%
\SNIP{Hybrids-Paper-Statements:thm:sri-vcrsd-extract-0}{%
\isakeywordONE{thm}\isamarkupfalse%
\ sri{\isacharunderscore}{\kern0pt}vcrsd{\isacharunderscore}{\kern0pt}extract%
\isanewline%
}%
\SNIP{Hybrids-Paper-Statements:thm:sri-vcrsd-extract-1}{%
\isa{{\isasymlbrakk}\isaconst{sri{\isacharunderscore}{\kern0pt}vcrsd}\ \isavar{L}\ \isavar{Kp}\ \isavar{d}\ \isavar{A}\ \isavar{B}{\isacharsemicolon}{\kern0pt}\ \isaconst{fresh}\ \isavar{w}\ \isavar{A}{\isacharsemicolon}{\kern0pt}\ \isaconst{fresh}\ \isavar{w}\ \isavar{B}{\isasymrbrakk}\ {\isasymLongrightarrow}\ {\isasymexists}\isabound{q}\ \isabound{Xs}\ \isabound{Ys}\ \isabound{n}\ \isabound{sx}\ \isabound{sy}{\isachardot}{\kern0pt}\ \isavar{A}\ {\isacharequal}{\kern0pt}\ {\isacharbrackleft}{\kern0pt}\isavar{w}{\isasymZpinj}\isaconst{trm{\isacharunderscore}{\kern0pt}lift}\ {\isadigit{0}}\ \isavar{d}\ \isabound{Xs}{\isacharbrackright}{\kern0pt}\isabound{q}\ {\isasymand}\ \isavar{B}\ {\isacharequal}{\kern0pt}\ {\isacharbrackleft}{\kern0pt}\isavar{w}{\isasymZpinj}\isaconst{trm{\isacharunderscore}{\kern0pt}lift}\ {\isadigit{0}}\ \isavar{d}\ \isabound{Ys}{\isacharbrackright}{\kern0pt}\isabound{q}\ {\isasymand}\ \isaconst{wftx}\ \isafree{E}\ \isabound{Xs}\ {\isasymand}\ \isaconst{wftx}\ \isafree{E}\ \isabound{Ys}\ {\isasymand}\ \isaconst{rko}\ \isavar{L}\ \isavar{Kp}\ \isabound{sx}\ \isabound{Xs}\ \isabound{n}\ {\isasymand}\ \isaconst{rko}\ \isavar{L}\ \isavar{Kp}\ \isabound{sy}\ \isabound{Ys}\ \isabound{n}\ {\isasymand}\ {\isacharparenleft}{\kern0pt}\isaconst{wftx}\ \isafree{E}\ \isavar{A}\ {\isasymlongrightarrow}\ \isaconst{wftx}\ \isafree{E}\ \isabound{q}{\isacharparenright}{\kern0pt}}%
}%
\SNIP{Hybrids-Paper-Statements:thm:sri-wstrue-NE-0}{%
\isakeywordONE{thm}\isamarkupfalse%
\ sri{\isacharunderscore}{\kern0pt}wstrue{\isacharunderscore}{\kern0pt}NE%
\isanewline%
}%
\SNIP{Hybrids-Paper-Statements:thm:sri-wstrue-NE-1}{%
\isa{{\isasymlbrakk}\isaconst{sri{\isacharunderscore}{\kern0pt}wstrue}\ \isavar{{\isasymsigma}}\ {\isacharparenleft}{\kern0pt}\isavar{a}\ \isactrlbold N{\isacharparenright}{\kern0pt}{\isacharsemicolon}{\kern0pt}\ {\isasymAnd}\isabound{s}\ \isabound{n}{\isachardot}{\kern0pt}\ \isaconst{rkT}\ \isabound{s}\ {\isacharparenleft}{\kern0pt}\isavar{{\isasymsigma}}\ {\isasymdownharpoonleft}\ \isavar{a}{\isacharparenright}{\kern0pt}\ \isabound{n}\ {\isasymLongrightarrow}\ \isavar{thesis}{\isasymrbrakk}\ {\isasymLongrightarrow}\ \isavar{thesis}}%
}%
\SNIP{Hybrids-Paper-Statements:context:sri-tab-re+2-0}{%
\isakeywordONE{context}\isamarkupfalse%
\ sri{\isacharunderscore}{\kern0pt}tab{\isacharunderscore}{\kern0pt}re%
}%
\SNIP{Hybrids-Paper-Statements:thm:anteC-ante-0}{%
\isakeywordONE{thm}\isamarkupfalse%
\ anteC{\isacharunderscore}{\kern0pt}ante%
\isanewline%
}%
\SNIP{Hybrids-Paper-Statements:thm:anteC-ante-1}{%
\isa{{\isasymlbrakk}\isavar{k}\ {\isasymin}\ \isafree{E}{\isacharsemicolon}{\kern0pt}\ \isaconst{length}\ \isavar{ts}\ {\isacharequal}{\kern0pt}\ \isafree{ar}\ \isavar{k}{\isasymrbrakk}\ {\isasymLongrightarrow}\ \isafree{anteC}\ \isavar{k}\ {\isasymlbrace}\isavar{ts}{\isasymrbrace}\ {\isacharequal}{\kern0pt}\ {\isasymlbrace}\isafree{ante}\ \isavar{k}\ \isavar{ts}{\isasymrbrace}}%
}%
\SNIP{Hybrids-Paper-Statements:thm:arC-ar-0}{%
\isakeywordONE{thm}\isamarkupfalse%
\ arC{\isacharunderscore}{\kern0pt}ar%
\isanewline%
}%
\SNIP{Hybrids-Paper-Statements:thm:arC-ar-1}{%
\isa{\isavar{k}\ {\isasymin}\ \isafree{E}\ {\isasymLongrightarrow}\ \isafree{arC}\ \isavar{k}\ \isavar{y}\ {\isacharequal}{\kern0pt}\ \isafree{ar}\ \isavar{k}}%
}%
\SNIP{Hybrids-Paper-Statements:thm:n2pr-rk-nind-0}{%
\isakeywordONE{thm}\isamarkupfalse%
\ n{\isadigit{2}}pr{\isacharunderscore}{\kern0pt}rk{\isacharunderscore}{\kern0pt}nind%
\isanewline%
}%
\SNIP{Hybrids-Paper-Statements:thm:n2pr-rk-nind-1}{%
\isa{\isaconst{n{\isadigit{2}}pr}\ {\isacharparenleft}{\kern0pt}{\isasymlambda}\isabound{x}\ \isabound{y}{\isachardot}{\kern0pt}\ {\isasymlbrace}\isaconst{try{\isacharunderscore}{\kern0pt}rule}\ \isaconst{sri{\isacharunderscore}{\kern0pt}nind}\ \isabound{x}\ \isabound{y}{\isasymrbrace}{\isacharparenright}{\kern0pt}}%
}%
\SNIP{Hybrids-Paper-Statements:thm:n2pr-rk-wrows-0}{%
\isakeywordONE{thm}\isamarkupfalse%
\ n{\isadigit{2}}pr{\isacharunderscore}{\kern0pt}rk{\isacharunderscore}{\kern0pt}wrows%
\isanewline%
}%
\SNIP{Hybrids-Paper-Statements:thm:n2pr-rk-wrows-1}{%
\isa{\isaconst{n{\isadigit{2}}pr}\ {\isacharparenleft}{\kern0pt}{\isasymlambda}\isabound{x}\ \isabound{y}{\isachardot}{\kern0pt}\ {\isasymlbrace}\isaconst{try{\isacharunderscore}{\kern0pt}rule}\ \isaconst{sri{\isacharunderscore}{\kern0pt}wrows}\ \isabound{x}\ \isabound{y}{\isasymrbrace}{\isacharparenright}{\kern0pt}}%
}%
\SNIP{Hybrids-Paper-Statements:thm:n2pr-rkd-E-0}{%
\isakeywordONE{thm}\isamarkupfalse%
\ n{\isadigit{2}}pr{\isacharunderscore}{\kern0pt}rkd{\isacharunderscore}{\kern0pt}E%
\isanewline%
}%
\SNIP{Hybrids-Paper-Statements:thm:n2pr-rkd-E-1}{%
\isa{\isaconst{n{\isadigit{2}}pr}\ {\isacharparenleft}{\kern0pt}{\isasymlambda}\isabound{x}\ \isabound{y}{\isachardot}{\kern0pt}\ {\isasymlbrace}\isaconst{try{\isacharunderscore}{\kern0pt}rule}\ \isaconst{rkd{\isacharunderscore}{\kern0pt}E}\ \isabound{x}\ \isabound{y}{\isasymrbrace}{\isacharparenright}{\kern0pt}}%
}%
\SNIP{Hybrids-Paper-Statements:thm:n2pr-rkd-I-0}{%
\isakeywordONE{thm}\isamarkupfalse%
\ n{\isadigit{2}}pr{\isacharunderscore}{\kern0pt}rkd{\isacharunderscore}{\kern0pt}I%
\isanewline%
}%
\SNIP{Hybrids-Paper-Statements:thm:n2pr-rkd-I-1}{%
\isa{\isaconst{n{\isadigit{2}}pr}\ {\isacharparenleft}{\kern0pt}{\isasymlambda}\isabound{x}\ \isabound{y}{\isachardot}{\kern0pt}\ {\isasymlbrace}\isaconst{try{\isacharunderscore}{\kern0pt}rule}\ \isaconst{rkd{\isacharunderscore}{\kern0pt}I}\ \isabound{x}\ \isabound{y}{\isasymrbrace}{\isacharparenright}{\kern0pt}}%
}%
\SNIP{Hybrids-Paper-Statements:thm:pr-anteC-0}{%
\isakeywordONE{thm}\isamarkupfalse%
\ pr{\isacharunderscore}{\kern0pt}anteC%
}%
\SNIP{Hybrids-Paper-Statements:thm:pr-arC-0}{%
\isakeywordONE{thm}\isamarkupfalse%
\ pr{\isacharunderscore}{\kern0pt}arC%
}%
\SNIP{Hybrids-Paper-Statements:thm:pr-mem-0}{%
\isakeywordONE{thm}\isamarkupfalse%
\ pr{\isacharunderscore}{\kern0pt}mem%
\isanewline%
}%
\SNIP{Hybrids-Paper-Statements:thm:pr-mem-1}{%
\isa{\isaconst{n{\isadigit{2}}pr}\ {\isacharparenleft}{\kern0pt}{\isasymlambda}\isabound{x}\ \isabound{y}{\isachardot}{\kern0pt}\ {\isasymlbrace}\isabound{x}\ {\isasymin}\ \isafree{E}{\isasymrbrace}{\isacharparenright}{\kern0pt}}%
}%
\SNIP{Hybrids-Paper-Statements:thm:rkd-E-iff-0}{%
\isakeywordONE{thm}\isamarkupfalse%
\ rkd{\isacharunderscore}{\kern0pt}E{\isacharunderscore}{\kern0pt}iff%
\isanewline%
}%
\SNIP{Hybrids-Paper-Statements:thm:rkd-E-iff-1}{%
\isa{\isaconst{rkd{\isacharunderscore}{\kern0pt}E}\ \isavar{P}\ \isavar{{\isasymGamma}}\ \isavar{c}\ {\isacharequal}{\kern0pt}\ \isaconst{sri{\isacharunderscore}{\kern0pt}E}\ \isavar{P}\ \isavar{{\isasymGamma}}\ \isavar{c}}%
}%
\SNIP{Hybrids-Paper-Statements:thm:rkd-I-iff-0}{%
\isakeywordONE{thm}\isamarkupfalse%
\ rkd{\isacharunderscore}{\kern0pt}I{\isacharunderscore}{\kern0pt}iff%
\isanewline%
}%
\SNIP{Hybrids-Paper-Statements:thm:rkd-I-iff-1}{%
\isa{\isaconst{rkd{\isacharunderscore}{\kern0pt}I}\ \isavar{P}\ \isavar{{\isasymGamma}}\ \isavar{c}\ {\isacharequal}{\kern0pt}\ \isaconst{sri{\isacharunderscore}{\kern0pt}I}\ \isavar{P}\ \isavar{{\isasymGamma}}\ \isavar{c}}%
}%
\SNIP{Hybrids-Paper-Statements:thm:rkr-C-eq-0}{%
\isakeywordONE{thm}\isamarkupfalse%
\ rkr{\isacharunderscore}{\kern0pt}C{\isacharunderscore}{\kern0pt}eq%
\isanewline%
}%
\SNIP{Hybrids-Paper-Statements:thm:rkr-C-eq-1}{%
\isa{\isaconst{rkr{\isacharunderscore}{\kern0pt}isF}\ \isavar{t}\ {\isasymLongrightarrow}\ \isaconst{rkr{\isacharunderscore}{\kern0pt}tsC}\ \isavar{t}\ {\isacharequal}{\kern0pt}\ \isaconst{rkr{\isacharunderscore}{\kern0pt}ts}\ \isavar{t}\isasep\isanewline%
}%
\SNIP{Hybrids-Paper-Statements:thm:rkr-C-eq-2}{%
\isaconst{rkr{\isacharunderscore}{\kern0pt}isF}\ \isavar{t}\ {\isasymLongrightarrow}\ \isaconst{rkr{\isacharunderscore}{\kern0pt}bdC}\ \isavar{t}\ {\isacharequal}{\kern0pt}\ \isaconst{rkr{\isacharunderscore}{\kern0pt}bd}\ \isavar{t}\isasep\isanewline%
}%
\SNIP{Hybrids-Paper-Statements:thm:rkr-C-eq-3}{%
\isaconst{rkr{\isacharunderscore}{\kern0pt}isF}\ \isavar{t}\ {\isasymLongrightarrow}\ \isaconst{decode}\ {\isacharparenleft}{\kern0pt}\isafree{anteC}\ {\isacharparenleft}{\kern0pt}\isaconst{rkr{\isacharunderscore}{\kern0pt}op}\ {\isacharparenleft}{\kern0pt}\isaconst{fst}\ {\isacharparenleft}{\kern0pt}\isaconst{rkr{\isacharunderscore}{\kern0pt}sp}\ \isavar{t}{\isacharparenright}{\kern0pt}{\isacharparenright}{\kern0pt}{\isacharparenright}{\kern0pt}\ {\isasymlbrace}\isaconst{rkr{\isacharunderscore}{\kern0pt}ts}\ \isavar{t}{\isasymrbrace}{\isacharparenright}{\kern0pt}\ {\isacharequal}{\kern0pt}\ \isafree{ante}\ {\isacharparenleft}{\kern0pt}\isaconst{rkr{\isacharunderscore}{\kern0pt}op}\ {\isacharparenleft}{\kern0pt}\isaconst{fst}\ {\isacharparenleft}{\kern0pt}\isaconst{rkr{\isacharunderscore}{\kern0pt}sp}\ \isavar{t}{\isacharparenright}{\kern0pt}{\isacharparenright}{\kern0pt}{\isacharparenright}{\kern0pt}\ {\isacharparenleft}{\kern0pt}\isaconst{rkr{\isacharunderscore}{\kern0pt}ts}\ \isavar{t}{\isacharparenright}{\kern0pt}}%
}%
\SNIP{Hybrids-Paper-Statements:thm:rkr-der-iff-0}{%
\isakeywordONE{thm}\isamarkupfalse%
\ rkr{\isacharunderscore}{\kern0pt}der{\isacharunderscore}{\kern0pt}iff%
\isanewline%
}%
\SNIP{Hybrids-Paper-Statements:thm:rkr-der-iff-1}{%
\isa{\isaconst{rkr{\isacharunderscore}{\kern0pt}der}\ \isavar{P}\ \isavar{{\isasymGamma}}\ \isavar{c}\ {\isacharequal}{\kern0pt}\ {\isacharparenleft}{\kern0pt}\isavar{P}\ {\isasymD}{\isasymlbrakk}\isavar{{\isasymGamma}}\ {\isasymturnstile}\ \isavar{c}{\isasymrbrakk}\ {\isasymor}\ \isaconst{sri{\isacharunderscore}{\kern0pt}wrows}\ \isavar{P}\ \isavar{{\isasymGamma}}\ \isavar{c}\ {\isasymor}\ \isaconst{sri{\isacharunderscore}{\kern0pt}nind}\ \isavar{P}\ \isavar{{\isasymGamma}}\ \isavar{c}\ {\isasymor}\ \isaconst{sri{\isacharunderscore}{\kern0pt}I}\ \isavar{P}\ \isavar{{\isasymGamma}}\ \isavar{c}\ {\isasymor}\ \isaconst{sri{\isacharunderscore}{\kern0pt}E}\ \isavar{P}\ \isavar{{\isasymGamma}}\ \isavar{c}\ {\isasymor}\ \isaconst{sri{\isacharunderscore}{\kern0pt}noX}\ \isavar{P}\ \isavar{{\isasymGamma}}\ \isavar{c}{\isacharparenright}{\kern0pt}}%
}%
\SNIP{Hybrids-Paper-Statements:thm:rkr-der-pr-0}{%
\isakeywordONE{thm}\isamarkupfalse%
\ rkr{\isacharunderscore}{\kern0pt}der{\isacharunderscore}{\kern0pt}pr%
\isanewline%
}%
\SNIP{Hybrids-Paper-Statements:thm:rkr-der-pr-1}{%
\isa{{\isasymlbrakk}\isaconst{n{\isadigit{2}}pr}\ {\isacharparenleft}{\kern0pt}{\isasymlambda}\isabound{x}\ \isabound{y}{\isachardot}{\kern0pt}\ {\isasymlbrace}\isavar{P}\ \isabound{x}\ \isabound{y}{\isasymrbrace}{\isacharparenright}{\kern0pt}{\isacharsemicolon}{\kern0pt}\ \isaconst{n{\isadigit{2}}pr}\ {\isacharparenleft}{\kern0pt}{\isasymlambda}\isabound{x}\ \isabound{y}{\isachardot}{\kern0pt}\ {\isasymlbrace}\isavar{H}\ \isabound{x}\ \isabound{y}{\isasymrbrace}{\isacharparenright}{\kern0pt}{\isacharsemicolon}{\kern0pt}\ \isaconst{n{\isadigit{2}}pr}\ {\isacharparenleft}{\kern0pt}{\isasymlambda}\isabound{x}\ \isabound{y}{\isachardot}{\kern0pt}\ {\isasymlbrace}\isavar{c}\ \isabound{x}\ \isabound{y}{\isasymrbrace}{\isacharparenright}{\kern0pt}{\isasymrbrakk}\ {\isasymLongrightarrow}\ \isaconst{n{\isadigit{2}}pr}\ {\isacharparenleft}{\kern0pt}{\isasymlambda}\isabound{x}\ \isabound{y}{\isachardot}{\kern0pt}\ {\isasymlbrace}\isaconst{rkr{\isacharunderscore}{\kern0pt}der}\ {\isacharparenleft}{\kern0pt}\isavar{P}\ \isabound{x}\ \isabound{y}{\isacharparenright}{\kern0pt}\ {\isacharparenleft}{\kern0pt}\isavar{H}\ \isabound{x}\ \isabound{y}{\isacharparenright}{\kern0pt}\ {\isacharparenleft}{\kern0pt}\isavar{c}\ \isabound{x}\ \isabound{y}{\isacharparenright}{\kern0pt}{\isasymrbrace}{\isacharparenright}{\kern0pt}}%
}%
\SNIP{Hybrids-Paper-Statements:thm:rkr-host-0}{%
\isakeywordONE{thm}\isamarkupfalse%
\ rkr{\isacharunderscore}{\kern0pt}host%
\isanewline%
}%
\SNIP{Hybrids-Paper-Statements:thm:rkr-host-1}{%
\isa{\isaconst{sri{\isacharunderscore}{\kern0pt}host}\ \isafree{slt}\ \isafree{sR}\ \isafree{E}\ \isafree{ar}\ \isafree{lv}\ \isafree{ante}\ \isaconst{sri{\isacharunderscore}{\kern0pt}noX}}%
}%
\SNIP{Hybrids-Paper-Statements:thm:rkr-ouniv-re-0}{%
\isakeywordONE{thm}\isamarkupfalse%
\ rkr{\isacharunderscore}{\kern0pt}ouniv{\isacharunderscore}{\kern0pt}re%
\isanewline%
}%
\SNIP{Hybrids-Paper-Statements:thm:rkr-ouniv-re-1}{%
\isa{\isaconst{renp}\ {\isacharparenleft}{\kern0pt}{\isasymlambda}\isabound{x}{\isachardot}{\kern0pt}\ \isaconst{rkr{\isacharunderscore}{\kern0pt}ent}\ {\isasymemptyset}\ {\isacharparenleft}{\kern0pt}\isaconst{ouniv}\ \isabound{x}{\isacharparenright}{\kern0pt}{\isacharparenright}{\kern0pt}}%
}%
\SNIP{Hybrids-Paper-Statements:thm:rkr-sfPfJ-n2pr-0}{%
\isakeywordONE{thm}\isamarkupfalse%
\ rkr{\isacharunderscore}{\kern0pt}sfPfJ{\isacharunderscore}{\kern0pt}n{\isadigit{2}}pr%
\isanewline%
}%
\SNIP{Hybrids-Paper-Statements:thm:rkr-sfPfJ-n2pr-1}{%
\isa{\isaconst{n{\isadigit{2}}pr}\ \isaconst{rkr{\isacharunderscore}{\kern0pt}sfPfJ}}%
}%
\SNIP{Hybrids-Paper-Statements:thm:rkr-sfdomp-0}{%
\isakeywordONE{thm}\isamarkupfalse%
\ rkr{\isacharunderscore}{\kern0pt}sfdomp%
\isanewline%
}%
\SNIP{Hybrids-Paper-Statements:thm:rkr-sfdomp-1}{%
\isa{\isaconst{sfdomp}\ \isaconst{rkr{\isacharunderscore}{\kern0pt}sfPfJ}\ \isavar{z}\ {\isacharequal}{\kern0pt}\ \isaconst{rkr{\isacharunderscore}{\kern0pt}ent}\ {\isacharparenleft}{\kern0pt}\isaconst{decode}\ {\isacharparenleft}{\kern0pt}\isaconst{cpx}\ \isavar{z}{\isacharparenright}{\kern0pt}{\isacharparenright}{\kern0pt}\ {\isacharparenleft}{\kern0pt}\isaconst{decode}\ {\isacharparenleft}{\kern0pt}\isaconst{cpy}\ \isavar{z}{\isacharparenright}{\kern0pt}{\isacharparenright}{\kern0pt}}%
}%
\SNIP{Hybrids-Paper-Statements:thm:sri-nind-iff-0}{%
\isakeywordONE{thm}\isamarkupfalse%
\ sri{\isacharunderscore}{\kern0pt}nind{\isacharunderscore}{\kern0pt}iff%
\isanewline%
}%
\SNIP{Hybrids-Paper-Statements:thm:sri-nind-iff-1}{%
\isa{\isaconst{sri{\isacharunderscore}{\kern0pt}nind}\ \isavar{P}\ \isavar{{\isasymGamma}}\ \isavar{cc}\ {\isacharequal}{\kern0pt}\ \isaconst{rkc{\isacharunderscore}{\kern0pt}ir{\isacharunderscore}{\kern0pt}nat{\isacharunderscore}{\kern0pt}ind{\isacharunderscore}{\kern0pt}sig}\ \isavar{P}\ \isavar{{\isasymGamma}}\ \isavar{cc}}%
}%
\SNIP{Hybrids-Paper-Statements:thm:sri-wrows-iff-0}{%
\isakeywordONE{thm}\isamarkupfalse%
\ sri{\isacharunderscore}{\kern0pt}wrows{\isacharunderscore}{\kern0pt}iff%
\isanewline%
}%
\SNIP{Hybrids-Paper-Statements:thm:sri-wrows-iff-1}{%
\isa{\isaconst{sri{\isacharunderscore}{\kern0pt}wrows}\ \isavar{P}\ \isavar{{\isasymGamma}}\ \isavar{cc}\ {\isacharequal}{\kern0pt}\ {\isacharparenleft}{\kern0pt}\isaconst{rkc{\isacharunderscore}{\kern0pt}ir{\isacharunderscore}{\kern0pt}sub{\isadigit{1}}}\ \isavar{P}\ \isavar{{\isasymGamma}}\ \isavar{cc}\ {\isasymor}\ \isaconst{rkc{\isacharunderscore}{\kern0pt}ir{\isacharunderscore}{\kern0pt}hyp}\ \isavar{P}\ \isavar{{\isasymGamma}}\ \isavar{cc}\ {\isasymor}\ \isaconst{rkc{\isacharunderscore}{\kern0pt}ir{\isacharunderscore}{\kern0pt}negE}\ \isavar{P}\ \isavar{{\isasymGamma}}\ \isavar{cc}\ {\isasymor}\ \isaconst{rkc{\isacharunderscore}{\kern0pt}ir{\isacharunderscore}{\kern0pt}disjI{\isadigit{1}}}\ \isavar{P}\ \isavar{{\isasymGamma}}\ \isavar{cc}\ {\isasymor}\ \isaconst{rkc{\isacharunderscore}{\kern0pt}ir{\isacharunderscore}{\kern0pt}disjI{\isadigit{2}}}\ \isavar{P}\ \isavar{{\isasymGamma}}\ \isavar{cc}\ {\isasymor}\ \isaconst{rkc{\isacharunderscore}{\kern0pt}ir{\isacharunderscore}{\kern0pt}eq{\isacharunderscore}{\kern0pt}subs}\ \isavar{P}\ \isavar{{\isasymGamma}}\ \isavar{cc}\ {\isasymor}\ \isaconst{rkc{\isacharunderscore}{\kern0pt}ir{\isacharunderscore}{\kern0pt}bot{\isacharunderscore}{\kern0pt}TE}\ \isavar{P}\ \isavar{{\isasymGamma}}\ \isavar{cc}\ {\isasymor}\ \isaconst{rkc{\isacharunderscore}{\kern0pt}ir{\isacharunderscore}{\kern0pt}conv}\ \isavar{P}\ \isavar{{\isasymGamma}}\ \isavar{cc}\ {\isasymor}\ \isaconst{rkc{\isacharunderscore}{\kern0pt}ir{\isacharunderscore}{\kern0pt}convE}\ \isavar{P}\ \isavar{{\isasymGamma}}\ \isavar{cc}\ {\isasymor}\ \isaconst{rkc{\isacharunderscore}{\kern0pt}ir{\isacharunderscore}{\kern0pt}conv{\isacharunderscore}{\kern0pt}eq}\ \isavar{P}\ \isavar{{\isasymGamma}}\ \isavar{cc}\ {\isasymor}\ \isaconst{rkc{\isacharunderscore}{\kern0pt}ir{\isacharunderscore}{\kern0pt}conv{\isacharunderscore}{\kern0pt}negE}\ \isavar{P}\ \isavar{{\isasymGamma}}\ \isavar{cc}\ {\isasymor}\ \isaconst{rkc{\isacharunderscore}{\kern0pt}ir{\isacharunderscore}{\kern0pt}R{\isacharunderscore}{\kern0pt}suc}\ \isavar{P}\ \isavar{{\isasymGamma}}\ \isavar{cc}{\isacharparenright}{\kern0pt}}%
}%
\SNIP{Hybrids-Paper-Statements:context:sri-tab+1-0}{%
\isakeywordONE{context}\isamarkupfalse%
\ sri{\isacharunderscore}{\kern0pt}tab%
}%
\SNIP{Hybrids-Paper-Statements:thm:ante-W-0}{%
\isakeywordONE{thm}\isamarkupfalse%
\ ante{\isacharunderscore}{\kern0pt}W%
\isanewline%
}%
\SNIP{Hybrids-Paper-Statements:thm:ante-W-1}{%
\isa{{\isasymlbrakk}\isavar{k}\ {\isasymin}\ \isafree{E}{\isacharsemicolon}{\kern0pt}\ \isaconst{length}\ \isavar{ts}\ {\isacharequal}{\kern0pt}\ \isafree{ar}\ \isavar{k}{\isacharsemicolon}{\kern0pt}\ {\isasymforall}\isabound{t}{\isasymin}\isaconst{set}\ \isavar{ts}{\isachardot}{\kern0pt}\ \isaconst{wftx}\ \isafree{E}\ \isabound{t}{\isasymrbrakk}\ {\isasymLongrightarrow}\ \isaconst{wftx}\ \isafree{E}\ {\isacharparenleft}{\kern0pt}\isafree{ante}\ \isavar{k}\ \isavar{ts}{\isacharparenright}{\kern0pt}}%
}%
\SNIP{Hybrids-Paper-Statements:thm:ante-acc-0}{%
\isakeywordONE{thm}\isamarkupfalse%
\ ante{\isacharunderscore}{\kern0pt}acc%
\isanewline%
}%
\SNIP{Hybrids-Paper-Statements:thm:ante-acc-1}{%
\isa{{\isasymlbrakk}\isavar{k}\ {\isasymin}\ \isafree{E}{\isacharsemicolon}{\kern0pt}\ {\isadigit{0}}\ {\isacharless}{\kern0pt}\ \isafree{ar}\ \isavar{k}{\isasymrbrakk}\ {\isasymLongrightarrow}\ \isaconst{wf{\isacharunderscore}{\kern0pt}on}\ \isactrlbold {\isasymnat}\ {\isacharbraceleft}{\kern0pt}{\isacharparenleft}{\kern0pt}\isabound{x}{\isacharcomma}{\kern0pt}\ \isabound{y}{\isacharparenright}{\kern0pt}{\isachardot}{\kern0pt}\ \isafree{slt}\ {\isacharparenleft}{\kern0pt}\isafree{lv}\ \isavar{k}{\isacharparenright}{\kern0pt}\ \isabound{x}\ \isabound{y}{\isacharbraceright}{\kern0pt}\ {\isasymor}\ {\isacharparenleft}{\kern0pt}{\isasymforall}\isabound{ts}{\isachardot}{\kern0pt}\ \isaconst{length}\ \isabound{ts}\ {\isacharequal}{\kern0pt}\ \isafree{ar}\ \isavar{k}\ {\isasymlongrightarrow}\ {\isacharparenleft}{\kern0pt}{\isasymexists}\isabound{{\isasympsi}}{\isachardot}{\kern0pt}\ \isafree{ante}\ \isavar{k}\ \isabound{ts}\ {\isacharequal}{\kern0pt}\ \isaconst{sri{\isacharunderscore}{\kern0pt}acc}\ {\isacharparenleft}{\kern0pt}\isafree{sR}\ {\isacharparenleft}{\kern0pt}\isafree{lv}\ \isavar{k}{\isacharparenright}{\kern0pt}{\isacharparenright}{\kern0pt}\ \isactrlbold {\isasymcdot}\ \isaconst{hd}\ \isabound{ts}\ \isactrlbold {\isasymand}\ \isabound{{\isasympsi}}{\isacharparenright}{\kern0pt}{\isacharparenright}{\kern0pt}\ {\isasymor}\ {\isacharparenleft}{\kern0pt}{\isasymforall}\isabound{ns}{\isachardot}{\kern0pt}\ \isaconst{length}\ \isabound{ns}\ {\isacharequal}{\kern0pt}\ \isafree{ar}\ \isavar{k}\ {\isasymlongrightarrow}\ \isaconst{sri{\isacharunderscore}{\kern0pt}okE}\ {\isacharparenleft}{\kern0pt}{\isasymlambda}\isabound{j}{\isachardot}{\kern0pt}\ \isafree{lv}\ \isabound{j}\ {\isacharless}{\kern0pt}\ \isafree{lv}\ \isavar{k}{\isacharparenright}{\kern0pt}\ {\isacharparenleft}{\kern0pt}\isafree{ante}\ \isavar{k}\ {\isacharparenleft}{\kern0pt}\isaconst{map}\ \isaconst{trm{\isacharunderscore}{\kern0pt}num}\ \isabound{ns}{\isacharparenright}{\kern0pt}{\isacharparenright}{\kern0pt}{\isacharparenright}{\kern0pt}}%
}%
\SNIP{Hybrids-Paper-Statements:thm:ante-gd-0}{%
\isakeywordONE{thm}\isamarkupfalse%
\ ante{\isacharunderscore}{\kern0pt}gd%
\isanewline%
}%
\SNIP{Hybrids-Paper-Statements:thm:ante-gd-1}{%
\isa{{\isasymlbrakk}\isavar{k}\ {\isasymin}\ \isafree{E}{\isacharsemicolon}{\kern0pt}\ \isaconst{length}\ \isavar{ns}\ {\isacharequal}{\kern0pt}\ \isafree{ar}\ \isavar{k}{\isasymrbrakk}\ {\isasymLongrightarrow}\ \isaconst{sri{\isacharunderscore}{\kern0pt}gd}\ \isafree{slt}\ \isafree{sR}\ \isafree{E}\ \isafree{lv}\ \isafree{ar}\ {\isacharparenleft}{\kern0pt}\isafree{lv}\ \isavar{k}{\isacharparenright}{\kern0pt}\ {\isacharparenleft}{\kern0pt}if\ {\isadigit{0}}\ {\isacharless}{\kern0pt}\ \isafree{ar}\ \isavar{k}\ then\ \isaconst{hd}\ \isavar{ns}\ else\ {\isadigit{0}}{\isacharparenright}{\kern0pt}\ {\isacharbraceleft}{\kern0pt}{\isacharbraceright}{\kern0pt}\ {\isacharbraceleft}{\kern0pt}{\isacharbraceright}{\kern0pt}\ {\isacharparenleft}{\kern0pt}\isafree{ante}\ \isavar{k}\ {\isacharparenleft}{\kern0pt}\isaconst{map}\ \isaconst{trm{\isacharunderscore}{\kern0pt}num}\ \isavar{ns}{\isacharparenright}{\kern0pt}{\isacharparenright}{\kern0pt}}%
}%
\SNIP{Hybrids-Paper-Statements:thm:ante-subf-0}{%
\isakeywordONE{thm}\isamarkupfalse%
\ ante{\isacharunderscore}{\kern0pt}subf%
\isanewline%
}%
\SNIP{Hybrids-Paper-Statements:thm:ante-subf-1}{%
\isa{{\isasymlbrakk}\isavar{k}\ {\isasymin}\ \isafree{E}{\isacharsemicolon}{\kern0pt}\ \isaconst{length}\ \isavar{ts}\ {\isacharequal}{\kern0pt}\ \isafree{ar}\ \isavar{k}{\isasymrbrakk}\ {\isasymLongrightarrow}\ \isavar{{\isasymsigma}}\ {\isasymdownharpoonleft}\ \isafree{ante}\ \isavar{k}\ \isavar{ts}\ {\isacharequal}{\kern0pt}\ \isafree{ante}\ \isavar{k}\ {\isacharparenleft}{\kern0pt}\isaconst{map}\ {\isacharparenleft}{\kern0pt}{\isacharparenleft}{\kern0pt}{\isasymdownharpoonleft}{\isacharparenright}{\kern0pt}\ \isavar{{\isasymsigma}}{\isacharparenright}{\kern0pt}\ \isavar{ts}{\isacharparenright}{\kern0pt}}%
}%
\SNIP{Hybrids-Paper-Statements:thm:app-spine-snoc-0}{%
\isakeywordONE{thm}\isamarkupfalse%
\ app{\isacharunderscore}{\kern0pt}spine{\isacharunderscore}{\kern0pt}snoc%
\isanewline%
}%
\SNIP{Hybrids-Paper-Statements:thm:app-spine-snoc-1}{%
\isa{\isaconst{app{\isacharunderscore}{\kern0pt}spine}\ \isavar{t}\ {\isacharparenleft}{\kern0pt}\isavar{xs}\ {\isacharat}{\kern0pt}\ {\isacharbrackleft}{\kern0pt}\isavar{y}{\isacharbrackright}{\kern0pt}{\isacharparenright}{\kern0pt}\ {\isacharequal}{\kern0pt}\ \isaconst{app{\isacharunderscore}{\kern0pt}spine}\ \isavar{t}\ \isavar{xs}\ \isactrlbold {\isasymcdot}\ \isavar{y}}%
}%
\SNIP{Hybrids-Paper-Statements:thm:rkr-isF-E-0}{%
\isakeywordONE{thm}\isamarkupfalse%
\ rkr{\isacharunderscore}{\kern0pt}isF{\isacharunderscore}{\kern0pt}E%
\isanewline%
}%
\SNIP{Hybrids-Paper-Statements:thm:rkr-isF-E-1}{%
\isa{\isaconst{rkr{\isacharunderscore}{\kern0pt}isF}\ \isavar{t}\ {\isasymLongrightarrow}\ \isavar{t}\ {\isacharequal}{\kern0pt}\ \isaconst{sri{\isacharunderscore}{\kern0pt}F}\ {\isacharparenleft}{\kern0pt}\isaconst{rkr{\isacharunderscore}{\kern0pt}op}\ {\isacharparenleft}{\kern0pt}\isaconst{fst}\ {\isacharparenleft}{\kern0pt}\isaconst{rkr{\isacharunderscore}{\kern0pt}sp}\ \isavar{t}{\isacharparenright}{\kern0pt}{\isacharparenright}{\kern0pt}{\isacharparenright}{\kern0pt}\ {\isacharparenleft}{\kern0pt}\isaconst{rkr{\isacharunderscore}{\kern0pt}ts}\ \isavar{t}{\isacharparenright}{\kern0pt}\ {\isacharparenleft}{\kern0pt}\isaconst{rkr{\isacharunderscore}{\kern0pt}bd}\ \isavar{t}{\isacharparenright}{\kern0pt}\isasep\isanewline%
}%
\SNIP{Hybrids-Paper-Statements:thm:rkr-isF-E-2}{%
\isaconst{rkr{\isacharunderscore}{\kern0pt}isF}\ \isavar{t}\ {\isasymLongrightarrow}\ \isaconst{length}\ {\isacharparenleft}{\kern0pt}\isaconst{rkr{\isacharunderscore}{\kern0pt}ts}\ \isavar{t}{\isacharparenright}{\kern0pt}\ {\isacharequal}{\kern0pt}\ \isafree{ar}\ {\isacharparenleft}{\kern0pt}\isaconst{rkr{\isacharunderscore}{\kern0pt}op}\ {\isacharparenleft}{\kern0pt}\isaconst{fst}\ {\isacharparenleft}{\kern0pt}\isaconst{rkr{\isacharunderscore}{\kern0pt}sp}\ \isavar{t}{\isacharparenright}{\kern0pt}{\isacharparenright}{\kern0pt}{\isacharparenright}{\kern0pt}\isasep\isanewline%
}%
\SNIP{Hybrids-Paper-Statements:thm:rkr-isF-E-3}{%
\isaconst{rkr{\isacharunderscore}{\kern0pt}isF}\ \isavar{t}\ {\isasymLongrightarrow}\ \isaconst{rkr{\isacharunderscore}{\kern0pt}op}\ {\isacharparenleft}{\kern0pt}\isaconst{fst}\ {\isacharparenleft}{\kern0pt}\isaconst{rkr{\isacharunderscore}{\kern0pt}sp}\ \isavar{t}{\isacharparenright}{\kern0pt}{\isacharparenright}{\kern0pt}\ {\isasymin}\ \isafree{E}}%
}%
\SNIP{Hybrids-Paper-Statements:thm:rku-S-0}{%
\isakeywordONE{thm}\isamarkupfalse%
\ rku{\isacharunderscore}{\kern0pt}S%
\isanewline%
}%
\SNIP{Hybrids-Paper-Statements:thm:rku-S-1}{%
\isa{\isaconst{rku{\isacharunderscore}{\kern0pt}rn}\ {\isacharparenleft}{\kern0pt}{\isacharbrackleft}{\kern0pt}\isavar{v}{\isasymZpinj}\isavar{s}{\isacharbrackright}{\kern0pt}\isavar{t}{\isacharparenright}{\kern0pt}\ {\isacharequal}{\kern0pt}\ {\isacharbrackleft}{\kern0pt}\isavar{v}{\isasymZpinj}\isaconst{rku{\isacharunderscore}{\kern0pt}rn}\ \isavar{s}{\isacharbrackright}{\kern0pt}\isaconst{rku{\isacharunderscore}{\kern0pt}rn}\ \isavar{t}\isasep\isanewline%
}%
\SNIP{Hybrids-Paper-Statements:thm:rku-S-2}{%
\isaconst{rku{\isacharunderscore}{\kern0pt}rn}\ {\isacharparenleft}{\kern0pt}\isaconst{lift}\ \isavar{v}\ \isavar{n}\ \isavar{t}{\isacharparenright}{\kern0pt}\ {\isacharequal}{\kern0pt}\ \isaconst{lift}\ \isavar{v}\ \isavar{n}\ {\isacharparenleft}{\kern0pt}\isaconst{rku{\isacharunderscore}{\kern0pt}rn}\ \isavar{t}{\isacharparenright}{\kern0pt}\isasep\isanewline%
}%
\SNIP{Hybrids-Paper-Statements:thm:rku-S-3}{%
\isaconst{rku{\isacharunderscore}{\kern0pt}rn}\ {\isacharbar}{\kern0pt}{\isacharbackquote}{\kern0pt}{\isacharbar}{\kern0pt}\ {\isacharbrackleft}{\kern0pt}\isavar{v}{\isasymZpinj}\isavar{s}{\isacharbrackright}{\kern0pt}\isavar{{\isasymGamma}}\ {\isacharequal}{\kern0pt}\ {\isacharbrackleft}{\kern0pt}\isavar{v}{\isasymZpinj}\isaconst{rku{\isacharunderscore}{\kern0pt}rn}\ \isavar{s}{\isacharbrackright}{\kern0pt}{\isacharparenleft}{\kern0pt}\isaconst{rku{\isacharunderscore}{\kern0pt}rn}\ {\isacharbar}{\kern0pt}{\isacharbackquote}{\kern0pt}{\isacharbar}{\kern0pt}\ \isavar{{\isasymGamma}}{\isacharparenright}{\kern0pt}\isasep\isanewline%
}%
\SNIP{Hybrids-Paper-Statements:thm:rku-S-4}{%
\isaconst{rku{\isacharunderscore}{\kern0pt}rn}\ {\isacharbar}{\kern0pt}{\isacharbackquote}{\kern0pt}{\isacharbar}{\kern0pt}\ \isaconst{lift}\ \isavar{v}\ \isavar{n}\ \isavar{{\isasymGamma}}\ {\isacharequal}{\kern0pt}\ \isaconst{lift}\ \isavar{v}\ \isavar{n}\ {\isacharparenleft}{\kern0pt}\isaconst{rku{\isacharunderscore}{\kern0pt}rn}\ {\isacharbar}{\kern0pt}{\isacharbackquote}{\kern0pt}{\isacharbar}{\kern0pt}\ \isavar{{\isasymGamma}}{\isacharparenright}{\kern0pt}\isasep\isanewline%
}%
\SNIP{Hybrids-Paper-Statements:thm:rku-S-5}{%
\isaconst{free}\ \isavar{i}\ {\isacharparenleft}{\kern0pt}\isaconst{rku{\isacharunderscore}{\kern0pt}rn}\ {\isacharbar}{\kern0pt}{\isacharbackquote}{\kern0pt}{\isacharbar}{\kern0pt}\ \isavar{{\isasymGamma}}{\isacharparenright}{\kern0pt}\ {\isacharequal}{\kern0pt}\ \isaconst{free}\ \isavar{i}\ \isavar{{\isasymGamma}}\isasep\isanewline%
}%
\SNIP{Hybrids-Paper-Statements:thm:rku-S-6}{%
\isaconst{wfc}\ \isavar{{\isasymGamma}}\ {\isasymLongrightarrow}\ \isaconst{rku{\isacharunderscore}{\kern0pt}rn}\ {\isacharbar}{\kern0pt}{\isacharbackquote}{\kern0pt}{\isacharbar}{\kern0pt}\ \isavar{{\isasymGamma}}\ {\isacharequal}{\kern0pt}\ \isavar{{\isasymGamma}}\isasep\isanewline%
}%
\SNIP{Hybrids-Paper-Statements:thm:rku-S-7}{%
\isaconst{wft}\ \isavar{t}\ {\isasymLongrightarrow}\ \isaconst{rku{\isacharunderscore}{\kern0pt}rn}\ \isavar{t}\ {\isacharequal}{\kern0pt}\ \isavar{t}\isasep\isanewline%
}%
\SNIP{Hybrids-Paper-Statements:thm:rku-S-8}{%
\isaconst{rku{\isacharunderscore}{\kern0pt}rn}\ {\isacharparenleft}{\kern0pt}\isaconst{bsub}\ \isavar{t}\ \isavar{b}{\isacharparenright}{\kern0pt}\ {\isacharequal}{\kern0pt}\ \isaconst{bsub}\ {\isacharparenleft}{\kern0pt}\isaconst{rku{\isacharunderscore}{\kern0pt}rn}\ \isavar{t}{\isacharparenright}{\kern0pt}\ {\isacharparenleft}{\kern0pt}\isaconst{rku{\isacharunderscore}{\kern0pt}rn}\ \isavar{b}{\isacharparenright}{\kern0pt}}%
}%
\SNIP{Hybrids-Paper-Statements:thm:rku-Tk-ante-0}{%
\isakeywordONE{thm}\isamarkupfalse%
\ rku{\isacharunderscore}{\kern0pt}Tk{\isacharunderscore}{\kern0pt}ante%
\isanewline%
}%
\SNIP{Hybrids-Paper-Statements:thm:rku-Tk-ante-1}{%
\isa{{\isasymlbrakk}\isavar{k}\ {\isasymin}\ \isafree{E}{\isacharsemicolon}{\kern0pt}\ \isaconst{length}\ \isavar{ts}\ {\isacharequal}{\kern0pt}\ \isafree{ar}\ \isavar{k}{\isasymrbrakk}\ {\isasymLongrightarrow}\ \isafree{ante}\ \isavar{k}\ \isavar{ts}\ {\isacharequal}{\kern0pt}\ \isaconst{trm{\isacharunderscore}{\kern0pt}subf}\ {\isacharparenleft}{\kern0pt}\isaconst{rku{\isacharunderscore}{\kern0pt}slf}\ \isavar{ts}{\isacharparenright}{\kern0pt}\ {\isacharparenleft}{\kern0pt}\isaconst{rku{\isacharunderscore}{\kern0pt}Tk}\ \isavar{k}{\isacharparenright}{\kern0pt}}%
}%
\SNIP{Hybrids-Paper-Statements:thm:rku-Tk-fresh-0}{%
\isakeywordONE{thm}\isamarkupfalse%
\ rku{\isacharunderscore}{\kern0pt}Tk{\isacharunderscore}{\kern0pt}fresh%
\isanewline%
}%
\SNIP{Hybrids-Paper-Statements:thm:rku-Tk-fresh-1}{%
\isa{\isavar{k}\ {\isasymin}\ \isafree{E}\ {\isasymLongrightarrow}\ \isaconst{fresh}\ {\isacharparenleft}{\kern0pt}\isafree{ar}\ \isavar{k}{\isacharparenright}{\kern0pt}\ {\isacharparenleft}{\kern0pt}\isaconst{rku{\isacharunderscore}{\kern0pt}Tk}\ \isavar{k}{\isacharparenright}{\kern0pt}}%
}%
\SNIP{Hybrids-Paper-Statements:thm:rku-host-here-0}{%
\isakeywordONE{thm}\isamarkupfalse%
\ rku{\isacharunderscore}{\kern0pt}host{\isacharunderscore}{\kern0pt}here%
\isanewline%
}%
\SNIP{Hybrids-Paper-Statements:thm:rku-host-here-1}{%
\isa{\isaconst{sri{\isacharunderscore}{\kern0pt}host}\ \isafree{slt}\ \isafree{sR}\ \isafree{E}\ \isafree{ar}\ \isafree{lv}\ \isafree{ante}\ \isaconst{sri{\isacharunderscore}{\kern0pt}noX}}%
}%
\SNIP{Hybrids-Paper-Statements:thm:rku-rnS-wfc-0}{%
\isakeywordONE{thm}\isamarkupfalse%
\ rku{\isacharunderscore}{\kern0pt}rnS{\isacharunderscore}{\kern0pt}wfc%
\isanewline%
}%
\SNIP{Hybrids-Paper-Statements:thm:rku-rnS-wfc-1}{%
\isa{\isaconst{wfc}\ \isavar{{\isasymGamma}}\ {\isasymLongrightarrow}\ \isaconst{rku{\isacharunderscore}{\kern0pt}rn}\ {\isacharbar}{\kern0pt}{\isacharbackquote}{\kern0pt}{\isacharbar}{\kern0pt}\ \isavar{{\isasymGamma}}\ {\isacharequal}{\kern0pt}\ \isavar{{\isasymGamma}}}%
}%
\SNIP{Hybrids-Paper-Statements:thm:rku-rn-F-0}{%
\isakeywordONE{thm}\isamarkupfalse%
\ rku{\isacharunderscore}{\kern0pt}rn{\isacharunderscore}{\kern0pt}F%
\isanewline%
}%
\SNIP{Hybrids-Paper-Statements:thm:rku-rn-F-1}{%
\isa{\isaconst{rku{\isacharunderscore}{\kern0pt}rn}\ {\isacharparenleft}{\kern0pt}\isaconst{sri{\isacharunderscore}{\kern0pt}F}\ \isavar{k}\ \isavar{ts}\ \isavar{b}{\isacharparenright}{\kern0pt}\ {\isacharequal}{\kern0pt}\ \isaconst{sri{\isacharunderscore}{\kern0pt}F}\ {\isacharparenleft}{\kern0pt}\isaconst{rku{\isacharunderscore}{\kern0pt}i}\ \isavar{k}{\isacharparenright}{\kern0pt}\ {\isacharparenleft}{\kern0pt}\isaconst{map}\ \isaconst{rku{\isacharunderscore}{\kern0pt}rn}\ \isavar{ts}{\isacharparenright}{\kern0pt}\ {\isacharparenleft}{\kern0pt}\isaconst{rku{\isacharunderscore}{\kern0pt}rn}\ \isavar{b}{\isacharparenright}{\kern0pt}}%
}%
\SNIP{Hybrids-Paper-Statements:thm:rku-rn-hstep-0}{%
\isakeywordONE{thm}\isamarkupfalse%
\ rku{\isacharunderscore}{\kern0pt}rn{\isacharunderscore}{\kern0pt}hstep%
\isanewline%
}%
\SNIP{Hybrids-Paper-Statements:thm:rku-rn-hstep-1}{%
\isa{\isaconst{hstep}\ \isavar{c}\ \isavar{c{\isacharprime}{\kern0pt}}\ {\isasymLongrightarrow}\ \isaconst{hstep}\ {\isacharparenleft}{\kern0pt}\isaconst{rku{\isacharunderscore}{\kern0pt}rn}\ \isavar{c}{\isacharparenright}{\kern0pt}\ {\isacharparenleft}{\kern0pt}\isaconst{rku{\isacharunderscore}{\kern0pt}rn}\ \isavar{c{\isacharprime}{\kern0pt}}{\isacharparenright}{\kern0pt}}%
}%
\SNIP{Hybrids-Paper-Statements:thm:rku-rn-wft-0}{%
\isakeywordONE{thm}\isamarkupfalse%
\ rku{\isacharunderscore}{\kern0pt}rn{\isacharunderscore}{\kern0pt}wft%
\isanewline%
}%
\SNIP{Hybrids-Paper-Statements:thm:rku-rn-wft-1}{%
\isa{\isaconst{wft}\ \isavar{t}\ {\isasymLongrightarrow}\ \isaconst{rku{\isacharunderscore}{\kern0pt}rn}\ \isavar{t}\ {\isacharequal}{\kern0pt}\ \isavar{t}}%
}%
\SNIP{Hybrids-Paper-Statements:thm:rkw-R-suc-0}{%
\isakeywordONE{thm}\isamarkupfalse%
\ rkw{\isacharunderscore}{\kern0pt}R{\isacharunderscore}{\kern0pt}suc%
\isanewline%
}%
\SNIP{Hybrids-Paper-Statements:thm:rkw-R-suc-1}{%
\isa{{\isasymlbrakk}\isavar{P}\ {\isasymC}{\isasymlbrakk}\isavar{{\isasymGamma}}\ {\isasymturnstile}\ \isavar{m}\ \isactrlbold N{\isasymrbrakk}{\isacharsemicolon}{\kern0pt}\ \isavar{P}\ {\isasymC}{\isasymlbrakk}\isavar{{\isasymGamma}}\ {\isasymturnstile}\ \isavar{h}\ \isactrlbold {\isasymcdot}\ \isavar{m}\ \isactrlbold {\isasymcdot}\ {\isacharparenleft}{\kern0pt}\isactrlbold R\ \isactrlbold {\isasymcdot}\ \isavar{g}\ \isactrlbold {\isasymcdot}\ \isavar{h}\ \isactrlbold {\isasymcdot}\ \isavar{m}{\isacharparenright}{\kern0pt}\ \isactrlbold N{\isasymrbrakk}{\isacharsemicolon}{\kern0pt}\ \isaconst{wftx}\ \isafree{E}\ \isavar{g}{\isasymrbrakk}\ {\isasymLongrightarrow}\ \isaconst{sri{\isacharunderscore}{\kern0pt}wrows}\ \isavar{P}\ \isavar{{\isasymGamma}}\ {\isacharparenleft}{\kern0pt}\isactrlbold R\ \isactrlbold {\isasymcdot}\ \isavar{g}\ \isactrlbold {\isasymcdot}\ \isavar{h}\ \isactrlbold {\isasymcdot}\ {\isacharparenleft}{\kern0pt}\isactrlbold S\ \isavar{m}{\isacharparenright}{\kern0pt}\ \isactrlbold {\isacharequal}{\kern0pt}\ \isavar{h}\ \isactrlbold {\isasymcdot}\ \isavar{m}\ \isactrlbold {\isasymcdot}\ {\isacharparenleft}{\kern0pt}\isactrlbold R\ \isactrlbold {\isasymcdot}\ \isavar{g}\ \isactrlbold {\isasymcdot}\ \isavar{h}\ \isactrlbold {\isasymcdot}\ \isavar{m}{\isacharparenright}{\kern0pt}{\isacharparenright}{\kern0pt}}%
}%
\SNIP{Hybrids-Paper-Statements:thm:rkw-bot-TE-0}{%
\isakeywordONE{thm}\isamarkupfalse%
\ rkw{\isacharunderscore}{\kern0pt}bot{\isacharunderscore}{\kern0pt}TE%
\isanewline%
}%
\SNIP{Hybrids-Paper-Statements:thm:rkw-bot-TE-1}{%
\isa{{\isasymlbrakk}\isavar{P}\ {\isasymC}{\isasymlbrakk}\isavar{{\isasymGamma}}\ {\isasymturnstile}\ \isactrlbold {\isasymbottom}\ \isactrlbold N{\isasymrbrakk}{\isacharsemicolon}{\kern0pt}\ \isaconst{wftx}\ \isafree{E}\ \isavar{p}{\isasymrbrakk}\ {\isasymLongrightarrow}\ \isaconst{sri{\isacharunderscore}{\kern0pt}wrows}\ \isavar{P}\ \isavar{{\isasymGamma}}\ \isavar{p}}%
}%
\SNIP{Hybrids-Paper-Statements:thm:rkw-conv-0}{%
\isakeywordONE{thm}\isamarkupfalse%
\ rkw{\isacharunderscore}{\kern0pt}conv%
\isanewline%
}%
\SNIP{Hybrids-Paper-Statements:thm:rkw-conv-1}{%
\isa{{\isasymlbrakk}\isavar{P}\ {\isasymC}{\isasymlbrakk}\isavar{{\isasymGamma}}\ {\isasymturnstile}\ \isavar{c{\isacharprime}{\kern0pt}}{\isasymrbrakk}{\isacharsemicolon}{\kern0pt}\ \isaconst{hstepx}\ \isafree{E}\ \isavar{c}\ \isavar{c{\isacharprime}{\kern0pt}}{\isasymrbrakk}\ {\isasymLongrightarrow}\ \isaconst{sri{\isacharunderscore}{\kern0pt}wrows}\ \isavar{P}\ \isavar{{\isasymGamma}}\ \isavar{c}}%
}%
\SNIP{Hybrids-Paper-Statements:thm:rkw-convE-0}{%
\isakeywordONE{thm}\isamarkupfalse%
\ rkw{\isacharunderscore}{\kern0pt}convE%
\isanewline%
}%
\SNIP{Hybrids-Paper-Statements:thm:rkw-convE-1}{%
\isa{{\isasymlbrakk}\isavar{P}\ {\isasymC}{\isasymlbrakk}\isavar{{\isasymGamma}}\ {\isasymturnstile}\ \isavar{c}{\isasymrbrakk}{\isacharsemicolon}{\kern0pt}\ \isaconst{hstepx}\ \isafree{E}\ \isavar{c}\ \isavar{c{\isacharprime}{\kern0pt}}{\isasymrbrakk}\ {\isasymLongrightarrow}\ \isaconst{sri{\isacharunderscore}{\kern0pt}wrows}\ \isavar{P}\ \isavar{{\isasymGamma}}\ \isavar{c{\isacharprime}{\kern0pt}}}%
}%
\SNIP{Hybrids-Paper-Statements:thm:rkw-conv-eq-0}{%
\isakeywordONE{thm}\isamarkupfalse%
\ rkw{\isacharunderscore}{\kern0pt}conv{\isacharunderscore}{\kern0pt}eq%
\isanewline%
}%
\SNIP{Hybrids-Paper-Statements:thm:rkw-conv-eq-1}{%
\isa{{\isasymlbrakk}\isavar{P}\ {\isasymC}{\isasymlbrakk}\isavar{{\isasymGamma}}\ {\isasymturnstile}\ \isavar{c{\isacharprime}{\kern0pt}}\ \isactrlbold N{\isasymrbrakk}{\isacharsemicolon}{\kern0pt}\ \isaconst{hstepx}\ \isafree{E}\ \isavar{c}\ \isavar{c{\isacharprime}{\kern0pt}}{\isasymrbrakk}\ {\isasymLongrightarrow}\ \isaconst{sri{\isacharunderscore}{\kern0pt}wrows}\ \isavar{P}\ \isavar{{\isasymGamma}}\ {\isacharparenleft}{\kern0pt}\isavar{c}\ \isactrlbold {\isacharequal}{\kern0pt}\ \isavar{c{\isacharprime}{\kern0pt}}{\isacharparenright}{\kern0pt}}%
}%
\SNIP{Hybrids-Paper-Statements:thm:rkw-conv-negE-0}{%
\isakeywordONE{thm}\isamarkupfalse%
\ rkw{\isacharunderscore}{\kern0pt}conv{\isacharunderscore}{\kern0pt}negE%
\isanewline%
}%
\SNIP{Hybrids-Paper-Statements:thm:rkw-conv-negE-1}{%
\isa{{\isasymlbrakk}\isavar{P}\ {\isasymC}{\isasymlbrakk}\isavar{{\isasymGamma}}\ {\isasymturnstile}\ \isactrlbold {\isasymnot}\isavar{c}{\isasymrbrakk}{\isacharsemicolon}{\kern0pt}\ \isaconst{hstepx}\ \isafree{E}\ \isavar{c}\ \isavar{c{\isacharprime}{\kern0pt}}{\isasymrbrakk}\ {\isasymLongrightarrow}\ \isaconst{sri{\isacharunderscore}{\kern0pt}wrows}\ \isavar{P}\ \isavar{{\isasymGamma}}\ {\isacharparenleft}{\kern0pt}\isactrlbold {\isasymnot}\isavar{c{\isacharprime}{\kern0pt}}{\isacharparenright}{\kern0pt}}%
}%
\SNIP{Hybrids-Paper-Statements:thm:rkw-disjI1-0}{%
\isakeywordONE{thm}\isamarkupfalse%
\ rkw{\isacharunderscore}{\kern0pt}disjI{\isadigit{1}}%
\isanewline%
}%
\SNIP{Hybrids-Paper-Statements:thm:rkw-disjI1-1}{%
\isa{{\isasymlbrakk}\isavar{P}\ {\isasymC}{\isasymlbrakk}\isavar{{\isasymGamma}}\ {\isasymturnstile}\ \isavar{a}{\isasymrbrakk}{\isacharsemicolon}{\kern0pt}\ \isaconst{wftx}\ \isafree{E}\ \isavar{b}{\isasymrbrakk}\ {\isasymLongrightarrow}\ \isaconst{sri{\isacharunderscore}{\kern0pt}wrows}\ \isavar{P}\ \isavar{{\isasymGamma}}\ {\isacharparenleft}{\kern0pt}\isavar{a}\ \isactrlbold {\isasymor}\ \isavar{b}{\isacharparenright}{\kern0pt}}%
}%
\SNIP{Hybrids-Paper-Statements:thm:rkw-disjI2-0}{%
\isakeywordONE{thm}\isamarkupfalse%
\ rkw{\isacharunderscore}{\kern0pt}disjI{\isadigit{2}}%
\isanewline%
}%
\SNIP{Hybrids-Paper-Statements:thm:rkw-disjI2-1}{%
\isa{{\isasymlbrakk}\isavar{P}\ {\isasymC}{\isasymlbrakk}\isavar{{\isasymGamma}}\ {\isasymturnstile}\ \isavar{b}{\isasymrbrakk}{\isacharsemicolon}{\kern0pt}\ \isaconst{wftx}\ \isafree{E}\ \isavar{a}{\isasymrbrakk}\ {\isasymLongrightarrow}\ \isaconst{sri{\isacharunderscore}{\kern0pt}wrows}\ \isavar{P}\ \isavar{{\isasymGamma}}\ {\isacharparenleft}{\kern0pt}\isavar{a}\ \isactrlbold {\isasymor}\ \isavar{b}{\isacharparenright}{\kern0pt}}%
}%
\SNIP{Hybrids-Paper-Statements:thm:rkw-eq-subs-0}{%
\isakeywordONE{thm}\isamarkupfalse%
\ rkw{\isacharunderscore}{\kern0pt}eq{\isacharunderscore}{\kern0pt}subs%
\isanewline%
}%
\SNIP{Hybrids-Paper-Statements:thm:rkw-eq-subs-1}{%
\isa{{\isasymlbrakk}\isavar{P}\ {\isasymC}{\isasymlbrakk}\isavar{{\isasymGamma}}\ {\isasymturnstile}\ \isavar{a}\ \isactrlbold {\isacharequal}{\kern0pt}\ \isavar{b}{\isasymrbrakk}{\isacharsemicolon}{\kern0pt}\ \isavar{P}\ {\isasymC}{\isasymlbrakk}\isavar{{\isasymGamma}}\ {\isasymturnstile}\ {\isacharbrackleft}{\kern0pt}\isavar{i}{\isasymZpinj}\isavar{a}{\isacharbrackright}{\kern0pt}\isavar{p}{\isasymrbrakk}{\isacharsemicolon}{\kern0pt}\ \isaconst{wftx}\ \isafree{E}\ \isavar{p}{\isasymrbrakk}\ {\isasymLongrightarrow}\ \isaconst{sri{\isacharunderscore}{\kern0pt}wrows}\ \isavar{P}\ \isavar{{\isasymGamma}}\ {\isacharparenleft}{\kern0pt}{\isacharbrackleft}{\kern0pt}\isavar{i}{\isasymZpinj}\isavar{b}{\isacharbrackright}{\kern0pt}\isavar{p}{\isacharparenright}{\kern0pt}}%
}%
\SNIP{Hybrids-Paper-Statements:thm:rkw-hyp-0}{%
\isakeywordONE{thm}\isamarkupfalse%
\ rkw{\isacharunderscore}{\kern0pt}hyp%
\isanewline%
}%
\SNIP{Hybrids-Paper-Statements:thm:rkw-hyp-1}{%
\isa{\isaconst{wftx}\ \isafree{E}\ \isavar{c}\ {\isasymLongrightarrow}\ \isaconst{sri{\isacharunderscore}{\kern0pt}wrows}\ \isavar{P}\ {\isacharparenleft}{\kern0pt}\isavar{c}\ {\isasymtriangleright}\ \isavar{{\isasymGamma}}{\isacharparenright}{\kern0pt}\ \isavar{c}}%
}%
\SNIP{Hybrids-Paper-Statements:thm:rkw-negE-0}{%
\isakeywordONE{thm}\isamarkupfalse%
\ rkw{\isacharunderscore}{\kern0pt}negE%
\isanewline%
}%
\SNIP{Hybrids-Paper-Statements:thm:rkw-negE-1}{%
\isa{{\isasymlbrakk}\isavar{P}\ {\isasymC}{\isasymlbrakk}\isavar{{\isasymGamma}}\ {\isasymturnstile}\ \isactrlbold {\isasymnot}\isavar{a}{\isasymrbrakk}{\isacharsemicolon}{\kern0pt}\ \isavar{P}\ {\isasymC}{\isasymlbrakk}\isavar{{\isasymGamma}}\ {\isasymturnstile}\ \isavar{a}{\isasymrbrakk}{\isacharsemicolon}{\kern0pt}\ \isaconst{wftx}\ \isafree{E}\ \isavar{c}{\isasymrbrakk}\ {\isasymLongrightarrow}\ \isaconst{sri{\isacharunderscore}{\kern0pt}wrows}\ \isavar{P}\ \isavar{{\isasymGamma}}\ \isavar{c}}%
}%
\SNIP{Hybrids-Paper-Statements:thm:rkw-sub1-0}{%
\isakeywordONE{thm}\isamarkupfalse%
\ rkw{\isacharunderscore}{\kern0pt}sub{\isadigit{1}}%
\isanewline%
}%
\SNIP{Hybrids-Paper-Statements:thm:rkw-sub1-1}{%
\isa{{\isasymlbrakk}\isavar{P}\ {\isasymC}{\isasymlbrakk}\isavar{{\isasymGamma}}\ {\isasymturnstile}\ \isavar{c}{\isasymrbrakk}{\isacharsemicolon}{\kern0pt}\ \isaconst{wfcW}\ {\isacharparenleft}{\kern0pt}\isaconst{wftx}\ \isafree{E}{\isacharparenright}{\kern0pt}\ \isavar{{\isasymGamma}}{\isacharsemicolon}{\kern0pt}\ \isaconst{wftx}\ \isafree{E}\ \isavar{c}{\isacharsemicolon}{\kern0pt}\ \isaconst{wftx}\ \isafree{E}\ \isavar{s}{\isasymrbrakk}\ {\isasymLongrightarrow}\ \isaconst{sri{\isacharunderscore}{\kern0pt}wrows}\ \isavar{P}\ {\isacharparenleft}{\kern0pt}{\isacharbrackleft}{\kern0pt}\isavar{v}{\isasymZpinj}\isavar{s}{\isacharbrackright}{\kern0pt}\isavar{{\isasymGamma}}{\isacharparenright}{\kern0pt}\ {\isacharparenleft}{\kern0pt}{\isacharbrackleft}{\kern0pt}\isavar{v}{\isasymZpinj}\isavar{s}{\isacharbrackright}{\kern0pt}\isavar{c}{\isacharparenright}{\kern0pt}}%
}%
\SNIP{Hybrids-Paper-Statements:thm:sri-EI-0}{%
\isakeywordONE{thm}\isamarkupfalse%
\ sri{\isacharunderscore}{\kern0pt}EI%
\isanewline%
}%
\SNIP{Hybrids-Paper-Statements:thm:sri-EI-1}{%
\isa{{\isasymlbrakk}\isavar{k}\ {\isasymin}\ \isafree{E}{\isacharsemicolon}{\kern0pt}\ \isaconst{length}\ \isavar{ts}\ {\isacharequal}{\kern0pt}\ \isafree{ar}\ \isavar{k}{\isacharsemicolon}{\kern0pt}\ \isaconst{wftx}\ \isafree{E}\ {\isacharparenleft}{\kern0pt}\isaconst{sri{\isacharunderscore}{\kern0pt}F}\ \isavar{k}\ \isavar{ts}\ \isavar{b}{\isacharparenright}{\kern0pt}{\isacharsemicolon}{\kern0pt}\ \isavar{P}\ {\isasymC}{\isasymlbrakk}\isavar{{\isasymGamma}}\ {\isasymturnstile}\ \isaconst{sri{\isacharunderscore}{\kern0pt}F}\ \isavar{k}\ \isavar{ts}\ \isavar{b}{\isasymrbrakk}{\isacharsemicolon}{\kern0pt}\ \isavar{P}\ {\isasymC}{\isasymlbrakk}\isavar{{\isasymGamma}}\ {\isasymturnstile}\ \isafree{ante}\ \isavar{k}\ \isavar{ts}{\isasymrbrakk}{\isasymrbrakk}\ {\isasymLongrightarrow}\ \isaconst{sri{\isacharunderscore}{\kern0pt}E}\ \isavar{P}\ \isavar{{\isasymGamma}}\ \isavar{b}}%
}%
\SNIP{Hybrids-Paper-Statements:thm:sri-F-canon-0}{%
\isakeywordONE{thm}\isamarkupfalse%
\ sri{\isacharunderscore}{\kern0pt}F{\isacharunderscore}{\kern0pt}canon%
\isanewline%
}%
\SNIP{Hybrids-Paper-Statements:thm:sri-F-canon-1}{%
\isa{\isaconst{sri{\isacharunderscore}{\kern0pt}F}\ \isavar{k}\ \isavar{ts}\ \isavar{b}\ {\isacharequal}{\kern0pt}\ \isaconst{kd{\isacharunderscore}{\kern0pt}canon}\ {\isacharparenleft}{\kern0pt}\isaconst{rkhI}\ \isavar{k}\ \isavar{ts}{\isacharparenright}{\kern0pt}\ \isactrlbold {\isasymcdot}\ \isavar{b}}%
}%
\SNIP{Hybrids-Paper-Statements:thm:sri-F-not-wft-0}{%
\isakeywordONE{thm}\isamarkupfalse%
\ sri{\isacharunderscore}{\kern0pt}F{\isacharunderscore}{\kern0pt}not{\isacharunderscore}{\kern0pt}wft%
\isanewline%
}%
\SNIP{Hybrids-Paper-Statements:thm:sri-F-not-wft-1}{%
\isa{\isavar{k}\ {\isasymin}\ \isafree{E}\ {\isasymLongrightarrow}\ {\isasymnot}\ \isaconst{wft}\ {\isacharparenleft}{\kern0pt}\isaconst{sri{\isacharunderscore}{\kern0pt}F}\ \isavar{k}\ \isavar{ts}\ \isavar{b}{\isacharparenright}{\kern0pt}}%
}%
\SNIP{Hybrids-Paper-Statements:thm:sri-F-subf-0}{%
\isakeywordONE{thm}\isamarkupfalse%
\ sri{\isacharunderscore}{\kern0pt}F{\isacharunderscore}{\kern0pt}subf%
\isanewline%
}%
\SNIP{Hybrids-Paper-Statements:thm:sri-F-subf-1}{%
\isa{\isavar{{\isasymsigma}}\ {\isasymdownharpoonleft}\ \isaconst{sri{\isacharunderscore}{\kern0pt}F}\ \isavar{k}\ \isavar{ts}\ \isavar{b}\ {\isacharequal}{\kern0pt}\ \isaconst{sri{\isacharunderscore}{\kern0pt}F}\ \isavar{k}\ {\isacharparenleft}{\kern0pt}\isaconst{map}\ {\isacharparenleft}{\kern0pt}{\isacharparenleft}{\kern0pt}{\isasymdownharpoonleft}{\isacharparenright}{\kern0pt}\ \isavar{{\isasymsigma}}{\isacharparenright}{\kern0pt}\ \isavar{ts}{\isacharparenright}{\kern0pt}\ {\isacharparenleft}{\kern0pt}\isavar{{\isasymsigma}}\ {\isasymdownharpoonleft}\ \isavar{b}{\isacharparenright}{\kern0pt}}%
}%
\SNIP{Hybrids-Paper-Statements:thm:sri-IBI-0}{%
\isakeywordONE{thm}\isamarkupfalse%
\ sri{\isacharunderscore}{\kern0pt}IBI%
\isanewline%
}%
\SNIP{Hybrids-Paper-Statements:thm:sri-IBI-1}{%
\isa{{\isasymlbrakk}\isavar{k}\ {\isasymin}\ \isafree{E}{\isacharsemicolon}{\kern0pt}\ \isaconst{length}\ \isavar{ts}\ {\isacharequal}{\kern0pt}\ \isafree{ar}\ \isavar{k}{\isacharsemicolon}{\kern0pt}\ \isaconst{wftx}\ \isafree{E}\ {\isacharparenleft}{\kern0pt}\isaconst{sri{\isacharunderscore}{\kern0pt}F}\ \isavar{k}\ \isavar{ts}\ \isavar{b}{\isacharparenright}{\kern0pt}{\isacharsemicolon}{\kern0pt}\ {\isasymforall}\isabound{t}{\isasymin}\isaconst{set}\ \isavar{ts}{\isachardot}{\kern0pt}\ \isavar{P}\ {\isasymC}{\isasymlbrakk}\isavar{{\isasymGamma}}\ {\isasymturnstile}\ \isabound{t}\ \isactrlbold N{\isasymrbrakk}{\isacharsemicolon}{\kern0pt}\ {\isasymforall}\isabound{{\isasymphi}}{\isasymin}\isaconst{set}\ {\isacharparenleft}{\kern0pt}\isavar{bnd}\ \isavar{k}\ \isavar{ts}{\isacharparenright}{\kern0pt}{\isachardot}{\kern0pt}\ \isavar{P}\ {\isasymC}{\isasymlbrakk}\isavar{{\isasymGamma}}\ {\isasymturnstile}\ \isabound{{\isasymphi}}{\isasymrbrakk}{\isacharsemicolon}{\kern0pt}\ \isavar{P}\ {\isasymC}{\isasymlbrakk}\isafree{ante}\ \isavar{k}\ \isavar{ts}\ {\isasymtriangleright}\ \isavar{{\isasymGamma}}\ {\isasymturnstile}\ \isavar{b}{\isasymrbrakk}{\isasymrbrakk}\ {\isasymLongrightarrow}\ \isaconst{sri{\isacharunderscore}{\kern0pt}IB}\ \isavar{bnd}\ \isavar{P}\ \isavar{{\isasymGamma}}\ {\isacharparenleft}{\kern0pt}\isaconst{sri{\isacharunderscore}{\kern0pt}F}\ \isavar{k}\ \isavar{ts}\ \isavar{b}{\isacharparenright}{\kern0pt}}%
}%
\SNIP{Hybrids-Paper-Statements:thm:sri-II-0}{%
\isakeywordONE{thm}\isamarkupfalse%
\ sri{\isacharunderscore}{\kern0pt}II%
\isanewline%
}%
\SNIP{Hybrids-Paper-Statements:thm:sri-II-1}{%
\isa{{\isasymlbrakk}\isavar{k}\ {\isasymin}\ \isafree{E}{\isacharsemicolon}{\kern0pt}\ \isaconst{length}\ \isavar{ts}\ {\isacharequal}{\kern0pt}\ \isafree{ar}\ \isavar{k}{\isacharsemicolon}{\kern0pt}\ \isaconst{wftx}\ \isafree{E}\ {\isacharparenleft}{\kern0pt}\isaconst{sri{\isacharunderscore}{\kern0pt}F}\ \isavar{k}\ \isavar{ts}\ \isavar{b}{\isacharparenright}{\kern0pt}{\isacharsemicolon}{\kern0pt}\ {\isasymforall}\isabound{t}{\isasymin}\isaconst{set}\ \isavar{ts}{\isachardot}{\kern0pt}\ \isavar{P}\ {\isasymC}{\isasymlbrakk}\isavar{{\isasymGamma}}\ {\isasymturnstile}\ \isabound{t}\ \isactrlbold N{\isasymrbrakk}{\isacharsemicolon}{\kern0pt}\ \isavar{P}\ {\isasymC}{\isasymlbrakk}\isafree{ante}\ \isavar{k}\ \isavar{ts}\ {\isasymtriangleright}\ \isavar{{\isasymGamma}}\ {\isasymturnstile}\ \isavar{b}{\isasymrbrakk}{\isasymrbrakk}\ {\isasymLongrightarrow}\ \isaconst{sri{\isacharunderscore}{\kern0pt}I}\ \isavar{P}\ \isavar{{\isasymGamma}}\ {\isacharparenleft}{\kern0pt}\isaconst{sri{\isacharunderscore}{\kern0pt}F}\ \isavar{k}\ \isavar{ts}\ \isavar{b}{\isacharparenright}{\kern0pt}}%
}%
\SNIP{Hybrids-Paper-Statements:thm:sri-I-IB-0}{%
\isakeywordONE{thm}\isamarkupfalse%
\ sri{\isacharunderscore}{\kern0pt}I{\isacharunderscore}{\kern0pt}IB%
\isanewline%
}%
\SNIP{Hybrids-Paper-Statements:thm:sri-I-IB-1}{%
\isa{\isaconst{sri{\isacharunderscore}{\kern0pt}I}\ {\isacharequal}{\kern0pt}\ \isaconst{sri{\isacharunderscore}{\kern0pt}IB}\ {\isacharparenleft}{\kern0pt}{\isasymlambda}{\isacharunderscore}{\kern0pt}\ {\isacharunderscore}{\kern0pt}{\isachardot}{\kern0pt}\ {\isacharbrackleft}{\kern0pt}{\isacharbrackright}{\kern0pt}{\isacharparenright}{\kern0pt}}%
}%
\SNIP{Hybrids-Paper-Statements:thm:sri-ante-closed-num-0}{%
\isakeywordONE{thm}\isamarkupfalse%
\ sri{\isacharunderscore}{\kern0pt}ante{\isacharunderscore}{\kern0pt}closed{\isacharunderscore}{\kern0pt}num%
\isanewline%
}%
\SNIP{Hybrids-Paper-Statements:thm:sri-ante-closed-num-1}{%
\isa{{\isasymlbrakk}\isavar{k}\ {\isasymin}\ \isafree{E}{\isacharsemicolon}{\kern0pt}\ \isaconst{length}\ \isavar{ns}\ {\isacharequal}{\kern0pt}\ \isafree{ar}\ \isavar{k}{\isasymrbrakk}\ {\isasymLongrightarrow}\ \isavar{{\isasymsigma}}\ {\isasymdownharpoonleft}\ \isafree{ante}\ \isavar{k}\ {\isacharparenleft}{\kern0pt}\isaconst{map}\ \isaconst{trm{\isacharunderscore}{\kern0pt}num}\ \isavar{ns}{\isacharparenright}{\kern0pt}\ {\isacharequal}{\kern0pt}\ \isafree{ante}\ \isavar{k}\ {\isacharparenleft}{\kern0pt}\isaconst{map}\ \isaconst{trm{\isacharunderscore}{\kern0pt}num}\ \isavar{ns}{\isacharparenright}{\kern0pt}}%
}%
\SNIP{Hybrids-Paper-Statements:thm:wftx-rk-F-0}{%
\isakeywordONE{thm}\isamarkupfalse%
\ wftx{\isacharunderscore}{\kern0pt}rk{\isacharunderscore}{\kern0pt}F%
\isanewline%
}%
\SNIP{Hybrids-Paper-Statements:thm:wftx-rk-F-1}{%
\isa{\isaconst{wftx}\ \isafree{E}\ {\isacharparenleft}{\kern0pt}\isaconst{sri{\isacharunderscore}{\kern0pt}F}\ \isavar{k}\ \isavar{ts}\ \isavar{b}{\isacharparenright}{\kern0pt}\ {\isacharequal}{\kern0pt}\ {\isacharparenleft}{\kern0pt}\isaconst{wftx}\ \isafree{E}\ {\isacharparenleft}{\kern0pt}\isaconst{sri{\isacharunderscore}{\kern0pt}c}\ \isavar{k}{\isacharparenright}{\kern0pt}\ {\isasymand}\ {\isacharparenleft}{\kern0pt}{\isasymforall}\isabound{t}{\isasymin}\isaconst{set}\ \isavar{ts}{\isachardot}{\kern0pt}\ \isaconst{wftx}\ \isafree{E}\ \isabound{t}{\isacharparenright}{\kern0pt}\ {\isasymand}\ \isaconst{wftx}\ \isafree{E}\ \isavar{b}{\isacharparenright}{\kern0pt}}%
}%
\SNIP{Hybrids-Paper-Statements:thm:wftx-rk-c-0}{%
\isakeywordONE{thm}\isamarkupfalse%
\ wftx{\isacharunderscore}{\kern0pt}rk{\isacharunderscore}{\kern0pt}c%
\isanewline%
}%
\SNIP{Hybrids-Paper-Statements:thm:wftx-rk-c-1}{%
\isa{\isavar{k}\ {\isasymin}\ \isafree{E}\ {\isasymLongrightarrow}\ \isaconst{wftx}\ \isafree{E}\ {\isacharparenleft}{\kern0pt}\isaconst{sri{\isacharunderscore}{\kern0pt}c}\ \isavar{k}{\isacharparenright}{\kern0pt}}%
}%
\SNIP{Hybrids-Paper-Statements:thm:E-code-0}{%
\isakeywordONE{thm}\isamarkupfalse%
\ E{\isacharunderscore}{\kern0pt}code%
\isanewline%
}%
\SNIP{Hybrids-Paper-Statements:thm:E-code-1}{%
\isa{\isavar{k}\ {\isasymin}\ \isafree{E}\ {\isasymLongrightarrow}\ {\isadigit{1}}{\isadigit{0}}\ {\isasymle}\ \isavar{k}}%
}%
\SNIP{Hybrids-Paper-Statements:thm:sri-gd-app0-0}{%
\isakeywordONE{thm}\isamarkupfalse%
\ sri{\isacharunderscore}{\kern0pt}gd{\isacharunderscore}{\kern0pt}app{\isadigit{0}}%
\isanewline%
}%
\SNIP{Hybrids-Paper-Statements:thm:sri-gd-app0-1}{%
\isa{{\isasymlbrakk}\isaconst{sri{\isacharunderscore}{\kern0pt}gd}\ \isafree{slt}\ \isafree{sR}\ \isafree{E}\ \isavar{rk}\ \isafree{ar}\ \isavar{r{\isadigit{0}}{\isachardot}{\kern0pt}{\isadigit{0}}}\ \isavar{{\isasymbeta}}\ {\isacharbraceleft}{\kern0pt}{\isacharbraceright}{\kern0pt}\ {\isacharbraceleft}{\kern0pt}{\isacharbraceright}{\kern0pt}\ {\isacharparenleft}{\kern0pt}\isavar{t}\ \isactrlbold {\isasymcdot}\ \isavar{u}{\isacharparenright}{\kern0pt}{\isacharsemicolon}{\kern0pt}\ {\isasymlbrakk}\isaconst{sri{\isacharunderscore}{\kern0pt}gd}\ \isafree{slt}\ \isafree{sR}\ \isafree{E}\ \isavar{rk}\ \isafree{ar}\ \isavar{r{\isadigit{0}}{\isachardot}{\kern0pt}{\isadigit{0}}}\ \isavar{{\isasymbeta}}\ {\isacharbraceleft}{\kern0pt}{\isacharbraceright}{\kern0pt}\ {\isacharbraceleft}{\kern0pt}{\isacharbraceright}{\kern0pt}\ \isavar{t}{\isacharsemicolon}{\kern0pt}\ \isaconst{sri{\isacharunderscore}{\kern0pt}gd}\ \isafree{slt}\ \isafree{sR}\ \isafree{E}\ \isavar{rk}\ \isafree{ar}\ \isavar{r{\isadigit{0}}{\isachardot}{\kern0pt}{\isadigit{0}}}\ \isavar{{\isasymbeta}}\ {\isacharbraceleft}{\kern0pt}{\isacharbraceright}{\kern0pt}\ {\isacharbraceleft}{\kern0pt}{\isacharbraceright}{\kern0pt}\ \isavar{u}{\isasymrbrakk}\ {\isasymLongrightarrow}\ \isavar{thesis}{\isacharsemicolon}{\kern0pt}\ {\isasymAnd}\isabound{b}{\isachardot}{\kern0pt}\ {\isasymlbrakk}\isavar{t}\ {\isacharequal}{\kern0pt}\ \isactrlbold A{\isacharsemicolon}{\kern0pt}\ \isavar{u}\ {\isacharequal}{\kern0pt}\ \isactrlbold {\isasymlambda}\isabound{b}{\isacharsemicolon}{\kern0pt}\ \isaconst{sri{\isacharunderscore}{\kern0pt}gd}\ \isafree{slt}\ \isafree{sR}\ \isafree{E}\ \isavar{rk}\ \isafree{ar}\ \isavar{r{\isadigit{0}}{\isachardot}{\kern0pt}{\isadigit{0}}}\ \isavar{{\isasymbeta}}\ {\isacharbraceleft}{\kern0pt}{\isadigit{0}}{\isacharbraceright}{\kern0pt}\ {\isacharbraceleft}{\kern0pt}{\isacharbraceright}{\kern0pt}\ \isabound{b}{\isasymrbrakk}\ {\isasymLongrightarrow}\ \isavar{thesis}{\isacharsemicolon}{\kern0pt}\ {\isasymAnd}\isabound{b}\ \isabound{k}{\isachardot}{\kern0pt}\ {\isasymlbrakk}\isavar{t}\ {\isacharequal}{\kern0pt}\ \isactrlbold {\isasymlambda}\isabound{b}{\isacharsemicolon}{\kern0pt}\ \isavar{u}\ {\isacharequal}{\kern0pt}\ \isactrlbold n\isabound{k}{\isacharsemicolon}{\kern0pt}\ \isaconst{sri{\isacharunderscore}{\kern0pt}gd}\ \isafree{slt}\ \isafree{sR}\ \isafree{E}\ \isavar{rk}\ \isafree{ar}\ \isavar{r{\isadigit{0}}{\isachardot}{\kern0pt}{\isadigit{0}}}\ \isavar{{\isasymbeta}}\ {\isacharbraceleft}{\kern0pt}{\isadigit{0}}{\isacharbraceright}{\kern0pt}\ {\isacharbraceleft}{\kern0pt}{\isacharbraceright}{\kern0pt}\ \isabound{b}{\isasymrbrakk}\ {\isasymLongrightarrow}\ \isavar{thesis}{\isacharsemicolon}{\kern0pt}\ {\isasymAnd}\isabound{j}\ \isabound{k}{\isachardot}{\kern0pt}\ {\isasymlbrakk}\isavar{t}\ {\isacharequal}{\kern0pt}\ \isaconst{trmOpr}\ \isabound{j}\ {\isadigit{0}}\ {\isacharbrackleft}{\kern0pt}{\isacharbrackright}{\kern0pt}{\isacharsemicolon}{\kern0pt}\ \isabound{j}\ {\isasymin}\ \isafree{E}{\isacharsemicolon}{\kern0pt}\ \isavar{rk}\ \isabound{j}\ {\isacharequal}{\kern0pt}\ \isavar{r{\isadigit{0}}{\isachardot}{\kern0pt}{\isadigit{0}}}{\isacharsemicolon}{\kern0pt}\ {\isadigit{0}}\ {\isacharless}{\kern0pt}\ \isafree{ar}\ \isabound{j}{\isacharsemicolon}{\kern0pt}\ \isavar{u}\ {\isacharequal}{\kern0pt}\ \isactrlbold n\isabound{k}{\isacharsemicolon}{\kern0pt}\ \isafree{slt}\ \isavar{r{\isadigit{0}}{\isachardot}{\kern0pt}{\isadigit{0}}}\ \isabound{k}\ \isavar{{\isasymbeta}}{\isasymrbrakk}\ {\isasymLongrightarrow}\ \isavar{thesis}{\isasymrbrakk}\ {\isasymLongrightarrow}\ \isavar{thesis}}%
}%
\SNIP{Hybrids-Paper-Statements:thm:sri-gd-bsub-0}{%
\isakeywordONE{thm}\isamarkupfalse%
\ sri{\isacharunderscore}{\kern0pt}gd{\isacharunderscore}{\kern0pt}bsub%
\isanewline%
}%
\SNIP{Hybrids-Paper-Statements:thm:sri-gd-bsub-1}{%
\isa{{\isasymlbrakk}\isaconst{sri{\isacharunderscore}{\kern0pt}gd}\ \isafree{slt}\ \isafree{sR}\ \isafree{E}\ \isavar{rk}\ \isafree{ar}\ \isavar{r{\isadigit{0}}{\isachardot}{\kern0pt}{\isadigit{0}}}\ \isavar{{\isasymbeta}}\ {\isacharbraceleft}{\kern0pt}{\isacharbraceright}{\kern0pt}\ {\isacharbraceleft}{\kern0pt}{\isacharbraceright}{\kern0pt}\ \isavar{b}{\isacharsemicolon}{\kern0pt}\ \isaconst{sri{\isacharunderscore}{\kern0pt}gd}\ \isafree{slt}\ \isafree{sR}\ \isafree{E}\ \isavar{rk}\ \isafree{ar}\ \isavar{r{\isadigit{0}}{\isachardot}{\kern0pt}{\isadigit{0}}}\ \isavar{{\isasymbeta}}\ {\isacharbraceleft}{\kern0pt}{\isacharbraceright}{\kern0pt}\ {\isacharbraceleft}{\kern0pt}{\isacharbraceright}{\kern0pt}\ \isavar{u}{\isasymrbrakk}\ {\isasymLongrightarrow}\ \isaconst{sri{\isacharunderscore}{\kern0pt}gd}\ \isafree{slt}\ \isafree{sR}\ \isafree{E}\ \isavar{rk}\ \isafree{ar}\ \isavar{r{\isadigit{0}}{\isachardot}{\kern0pt}{\isadigit{0}}}\ \isavar{{\isasymbeta}}\ {\isacharbraceleft}{\kern0pt}{\isacharbraceright}{\kern0pt}\ {\isacharbraceleft}{\kern0pt}{\isacharbraceright}{\kern0pt}\ {\isacharparenleft}{\kern0pt}\isaconst{bsub}\ \isavar{u}\ \isavar{b}{\isacharparenright}{\kern0pt}}%
}%
\SNIP{Hybrids-Paper-Statements:thm:sri-gd-c-inv-0}{%
\isakeywordONE{thm}\isamarkupfalse%
\ sri{\isacharunderscore}{\kern0pt}gd{\isacharunderscore}{\kern0pt}c{\isacharunderscore}{\kern0pt}inv%
\isanewline%
}%
\SNIP{Hybrids-Paper-Statements:thm:sri-gd-c-inv-1}{%
\isa{{\isasymlbrakk}\isaconst{sri{\isacharunderscore}{\kern0pt}gd}\ \isafree{slt}\ \isafree{sR}\ \isafree{E}\ \isavar{rk}\ \isafree{ar}\ \isavar{r{\isadigit{0}}{\isachardot}{\kern0pt}{\isadigit{0}}}\ \isavar{{\isasymbeta}}\ \isavar{N}\ \isavar{M}\ {\isacharparenleft}{\kern0pt}\isaconst{trmOpr}\ \isavar{k}\ {\isadigit{0}}\ {\isacharbrackleft}{\kern0pt}{\isacharbrackright}{\kern0pt}{\isacharparenright}{\kern0pt}{\isacharsemicolon}{\kern0pt}\ \isavar{k}\ {\isasymin}\ \isafree{E}{\isasymrbrakk}\ {\isasymLongrightarrow}\ \isavar{rk}\ \isavar{k}\ {\isacharless}{\kern0pt}\ \isavar{r{\isadigit{0}}{\isachardot}{\kern0pt}{\isadigit{0}}}}%
}%
\SNIP{Hybrids-Paper-Statements:thm:sri-gd-inst-0}{%
\isakeywordONE{thm}\isamarkupfalse%
\ sri{\isacharunderscore}{\kern0pt}gd{\isacharunderscore}{\kern0pt}inst%
\isanewline%
}%
\SNIP{Hybrids-Paper-Statements:thm:sri-gd-inst-1}{%
\isa{\isaconst{sri{\isacharunderscore}{\kern0pt}gd}\ \isafree{slt}\ \isafree{sR}\ \isafree{E}\ \isavar{rk}\ \isafree{ar}\ \isavar{r{\isadigit{0}}{\isachardot}{\kern0pt}{\isadigit{0}}}\ \isavar{{\isasymbeta}}\ {\isacharbraceleft}{\kern0pt}{\isadigit{0}}{\isacharbraceright}{\kern0pt}\ {\isacharbraceleft}{\kern0pt}{\isacharbraceright}{\kern0pt}\ \isavar{b}\ {\isasymLongrightarrow}\ \isaconst{sri{\isacharunderscore}{\kern0pt}gd}\ \isafree{slt}\ \isafree{sR}\ \isafree{E}\ \isavar{rk}\ \isafree{ar}\ \isavar{r{\isadigit{0}}{\isachardot}{\kern0pt}{\isadigit{0}}}\ \isavar{{\isasymbeta}}\ {\isacharbraceleft}{\kern0pt}{\isacharbraceright}{\kern0pt}\ {\isacharbraceleft}{\kern0pt}{\isacharbraceright}{\kern0pt}\ {\isacharparenleft}{\kern0pt}\isaconst{bsub}\ {\isacharparenleft}{\kern0pt}\isactrlbold n\isavar{k}{\isacharparenright}{\kern0pt}\ \isavar{b}{\isacharparenright}{\kern0pt}}%
}%
\SNIP{Hybrids-Paper-Statements:thm:sri-gd-num-0}{%
\isakeywordONE{thm}\isamarkupfalse%
\ sri{\isacharunderscore}{\kern0pt}gd{\isacharunderscore}{\kern0pt}num%
\isanewline%
}%
\SNIP{Hybrids-Paper-Statements:thm:sri-gd-num-1}{%
\isa{\isaconst{sri{\isacharunderscore}{\kern0pt}gd}\ \isafree{slt}\ \isafree{sR}\ \isafree{E}\ \isavar{rk}\ \isafree{ar}\ \isavar{r{\isadigit{0}}{\isachardot}{\kern0pt}{\isadigit{0}}}\ \isavar{{\isasymbeta}}\ \isavar{N}\ \isavar{M}\ {\isacharparenleft}{\kern0pt}\isactrlbold n\isavar{k}{\isacharparenright}{\kern0pt}}%
}%
\SNIP{Hybrids-Paper-Statements:thm:sri-gd-or0-0}{%
\isakeywordONE{thm}\isamarkupfalse%
\ sri{\isacharunderscore}{\kern0pt}gd{\isacharunderscore}{\kern0pt}or{\isadigit{0}}%
\isanewline%
}%
\SNIP{Hybrids-Paper-Statements:thm:sri-gd-or0-1}{%
\isa{\isaconst{sri{\isacharunderscore}{\kern0pt}gd}\ \isafree{slt}\ \isafree{sR}\ \isafree{E}\ \isavar{rk}\ \isafree{ar}\ \isavar{r{\isadigit{0}}{\isachardot}{\kern0pt}{\isadigit{0}}}\ \isavar{{\isasymbeta}}\ {\isacharbraceleft}{\kern0pt}{\isacharbraceright}{\kern0pt}\ {\isacharbraceleft}{\kern0pt}{\isacharbraceright}{\kern0pt}\ {\isacharparenleft}{\kern0pt}\isavar{a}\ \isactrlbold {\isasymor}\ \isavar{b}{\isacharparenright}{\kern0pt}\ {\isasymLongrightarrow}\ \isaconst{sri{\isacharunderscore}{\kern0pt}gd}\ \isafree{slt}\ \isafree{sR}\ \isafree{E}\ \isavar{rk}\ \isafree{ar}\ \isavar{r{\isadigit{0}}{\isachardot}{\kern0pt}{\isadigit{0}}}\ \isavar{{\isasymbeta}}\ {\isacharbraceleft}{\kern0pt}{\isacharbraceright}{\kern0pt}\ {\isacharbraceleft}{\kern0pt}{\isacharbraceright}{\kern0pt}\ \isavar{a}\ {\isasymand}\ {\isacharparenleft}{\kern0pt}\isaconst{sri{\isacharunderscore}{\kern0pt}gd}\ \isafree{slt}\ \isafree{sR}\ \isafree{E}\ \isavar{rk}\ \isafree{ar}\ \isavar{r{\isadigit{0}}{\isachardot}{\kern0pt}{\isadigit{0}}}\ \isavar{{\isasymbeta}}\ {\isacharbraceleft}{\kern0pt}{\isacharbraceright}{\kern0pt}\ {\isacharbraceleft}{\kern0pt}{\isacharbraceright}{\kern0pt}\ \isavar{b}\ {\isasymor}\ {\isacharparenleft}{\kern0pt}{\isasymexists}\isabound{k}{\isachardot}{\kern0pt}\ \isavar{a}\ {\isacharequal}{\kern0pt}\ \isactrlbold {\isasymnot}\isafree{sR}\ \isavar{r{\isadigit{0}}{\isachardot}{\kern0pt}{\isadigit{0}}}\ \isactrlbold {\isasymcdot}\ {\isacharparenleft}{\kern0pt}\isactrlbold n\isabound{k}{\isacharparenright}{\kern0pt}\ \isactrlbold {\isasymcdot}\ {\isacharparenleft}{\kern0pt}\isactrlbold n\isavar{{\isasymbeta}}{\isacharparenright}{\kern0pt}\ {\isasymand}\ {\isasymnot}\ \isafree{slt}\ \isavar{r{\isadigit{0}}{\isachardot}{\kern0pt}{\isadigit{0}}}\ \isabound{k}\ \isavar{{\isasymbeta}}{\isacharparenright}{\kern0pt}\ {\isasymor}\ {\isacharparenleft}{\kern0pt}{\isasymexists}\isabound{m}\ \isabound{k}{\isachardot}{\kern0pt}\ \isavar{a}\ {\isacharequal}{\kern0pt}\ \isactrlbold {\isasymnot}\isactrlbold n\isabound{m}\ \isactrlbold {\isacharequal}{\kern0pt}\ \isactrlbold n\isabound{k}\ {\isasymand}\ \isabound{m}\ {\isasymnoteq}\ \isabound{k}{\isacharparenright}{\kern0pt}{\isacharparenright}{\kern0pt}}%
}%
\SNIP{Hybrids-Paper-Statements:thm:sri-gd-subst-0}{%
\isakeywordONE{thm}\isamarkupfalse%
\ sri{\isacharunderscore}{\kern0pt}gd{\isacharunderscore}{\kern0pt}subst%
\isanewline%
}%
\SNIP{Hybrids-Paper-Statements:thm:sri-gd-subst-1}{%
\isa{{\isasymlbrakk}\isaconst{sri{\isacharunderscore}{\kern0pt}gd}\ \isafree{slt}\ \isafree{sR}\ \isafree{E}\ \isavar{rk}\ \isafree{ar}\ \isavar{r{\isadigit{0}}{\isachardot}{\kern0pt}{\isadigit{0}}}\ \isavar{{\isasymbeta}}\ \isavar{N}\ \isavar{M}\ \isavar{t}{\isacharsemicolon}{\kern0pt}\ \isavar{M}\ {\isasymsubseteq}\ \isavar{N}{\isacharsemicolon}{\kern0pt}\ \isaconst{sri{\isacharunderscore}{\kern0pt}sc}\ \isafree{slt}\ \isafree{sR}\ \isafree{E}\ \isavar{rk}\ \isafree{ar}\ \isavar{r{\isadigit{0}}{\isachardot}{\kern0pt}{\isadigit{0}}}\ \isavar{{\isasymbeta}}\ \isavar{N}\ \isavar{M}\ \isavar{f}\ \isavar{N{\isacharprime}{\kern0pt}}\ \isavar{M{\isacharprime}{\kern0pt}}{\isasymrbrakk}\ {\isasymLongrightarrow}\ \isaconst{sri{\isacharunderscore}{\kern0pt}gd}\ \isafree{slt}\ \isafree{sR}\ \isafree{E}\ \isavar{rk}\ \isafree{ar}\ \isavar{r{\isadigit{0}}{\isachardot}{\kern0pt}{\isadigit{0}}}\ \isavar{{\isasymbeta}}\ \isavar{N{\isacharprime}{\kern0pt}}\ \isavar{M{\isacharprime}{\kern0pt}}\ {\isacharparenleft}{\kern0pt}\isavar{f}\ {\isasymdownharpoonleft}\ \isavar{t}{\isacharparenright}{\kern0pt}}%
}%
\SNIP{Hybrids-Paper-Statements:context:sri-tab-lv-0}{%
\isakeywordONE{context}\isamarkupfalse%
\ sri{\isacharunderscore}{\kern0pt}tab{\isacharunderscore}{\kern0pt}lv%
}%
\SNIP{Hybrids-Paper-Statements:thm:ante-lv-0}{%
\isakeywordONE{thm}\isamarkupfalse%
\ ante{\isacharunderscore}{\kern0pt}lv%
\isanewline%
}%
\SNIP{Hybrids-Paper-Statements:thm:ante-lv-1}{%
\isa{{\isasymlbrakk}\isavar{k}\ {\isasymin}\ \isafree{E}{\isacharsemicolon}{\kern0pt}\ \isaconst{length}\ \isavar{ts}\ {\isacharequal}{\kern0pt}\ \isafree{ar}\ \isavar{k}{\isacharsemicolon}{\kern0pt}\ {\isasymforall}\isabound{t}{\isasymin}\isaconst{set}\ \isavar{ts}{\isachardot}{\kern0pt}\ \isaconst{sri{\isacharunderscore}{\kern0pt}okE}\ {\isacharparenleft}{\kern0pt}{\isasymlambda}\isabound{j}{\isachardot}{\kern0pt}\ \isafree{lv}\ \isabound{j}\ {\isacharless}{\kern0pt}\ \isafree{lv}\ \isavar{k}{\isacharparenright}{\kern0pt}\ \isabound{t}{\isasymrbrakk}\ {\isasymLongrightarrow}\ \isaconst{sri{\isacharunderscore}{\kern0pt}okE}\ {\isacharparenleft}{\kern0pt}{\isasymlambda}\isabound{j}{\isachardot}{\kern0pt}\ \isafree{lv}\ \isabound{j}\ {\isacharless}{\kern0pt}\ \isafree{lv}\ \isavar{k}{\isacharparenright}{\kern0pt}\ {\isacharparenleft}{\kern0pt}\isafree{ante}\ \isavar{k}\ \isavar{ts}{\isacharparenright}{\kern0pt}}%
}%
\SNIP{Hybrids-Paper-Statements:thm:rku-Tk-lv-0}{%
\isakeywordONE{thm}\isamarkupfalse%
\ rku{\isacharunderscore}{\kern0pt}Tk{\isacharunderscore}{\kern0pt}lv%
\isanewline%
}%
\SNIP{Hybrids-Paper-Statements:thm:rku-Tk-lv-1}{%
\isa{\isavar{k}\ {\isasymin}\ \isafree{E}\ {\isasymLongrightarrow}\ \isaconst{sri{\isacharunderscore}{\kern0pt}okE}\ {\isacharparenleft}{\kern0pt}{\isasymlambda}\isabound{j}{\isachardot}{\kern0pt}\ \isafree{lv}\ \isabound{j}\ {\isacharless}{\kern0pt}\ \isafree{lv}\ \isavar{k}{\isacharparenright}{\kern0pt}\ {\isacharparenleft}{\kern0pt}\isaconst{rku{\isacharunderscore}{\kern0pt}Tk}\ \isavar{k}{\isacharparenright}{\kern0pt}}%
}%
\SNIP{Hybrids-Paper-Statements:thm:rku-emb-ante-0}{%
\isakeywordONE{thm}\isamarkupfalse%
\ rku{\isacharunderscore}{\kern0pt}emb{\isacharunderscore}{\kern0pt}ante%
\isanewline%
}%
\SNIP{Hybrids-Paper-Statements:thm:rku-emb-ante-1}{%
\isa{{\isasymlbrakk}\isavar{k}\ {\isasymin}\ \isafree{E}{\isacharsemicolon}{\kern0pt}\ \isaconst{length}\ \isavar{ts}\ {\isacharequal}{\kern0pt}\ \isafree{ar}\ \isavar{k}{\isasymrbrakk}\ {\isasymLongrightarrow}\ \isaconst{rku{\isacharunderscore}{\kern0pt}rn}\ {\isacharparenleft}{\kern0pt}\isafree{ante}\ \isavar{k}\ \isavar{ts}{\isacharparenright}{\kern0pt}\ {\isacharequal}{\kern0pt}\ \isaconst{rku{\isacharunderscore}{\kern0pt}ante}\ {\isacharparenleft}{\kern0pt}\isaconst{rku{\isacharunderscore}{\kern0pt}i}\ \isavar{k}{\isacharparenright}{\kern0pt}\ {\isacharparenleft}{\kern0pt}\isaconst{map}\ \isaconst{rku{\isacharunderscore}{\kern0pt}rn}\ \isavar{ts}{\isacharparenright}{\kern0pt}}%
}%
\SNIP{Hybrids-Paper-Statements:thm:rku-good-i-0}{%
\isakeywordONE{thm}\isamarkupfalse%
\ rku{\isacharunderscore}{\kern0pt}good{\isacharunderscore}{\kern0pt}i%
\isanewline%
}%
\SNIP{Hybrids-Paper-Statements:thm:rku-good-i-1}{%
\isa{\isavar{k}\ {\isasymin}\ \isafree{E}\ {\isasymLongrightarrow}\ \isaconst{rku{\isacharunderscore}{\kern0pt}good}\ {\isacharparenleft}{\kern0pt}\isaconst{rku{\isacharunderscore}{\kern0pt}i}\ \isavar{k}{\isacharparenright}{\kern0pt}}%
}%
\SNIP{Hybrids-Paper-Statements:thm:rku-iL-stab-0}{%
\isakeywordONE{thm}\isamarkupfalse%
\ rku{\isacharunderscore}{\kern0pt}iL{\isacharunderscore}{\kern0pt}stab%
\isanewline%
}%
\SNIP{Hybrids-Paper-Statements:thm:rku-iL-stab-1}{%
\isa{{\isasymlbrakk}\isavar{k}\ {\isasymin}\ \isafree{E}{\isacharsemicolon}{\kern0pt}\ \isafree{lv}\ \isavar{k}\ {\isacharless}{\kern0pt}\ \isavar{l}{\isasymrbrakk}\ {\isasymLongrightarrow}\ \isaconst{rku{\isacharunderscore}{\kern0pt}iL}\ \isavar{l}\ \isavar{k}\ {\isacharequal}{\kern0pt}\ \isaconst{rku{\isacharunderscore}{\kern0pt}i}\ \isavar{k}}%
}%
\SNIP{Hybrids-Paper-Statements:thm:rku-i-E-0}{%
\isakeywordONE{thm}\isamarkupfalse%
\ rku{\isacharunderscore}{\kern0pt}i{\isacharunderscore}{\kern0pt}E%
\isanewline%
}%
\SNIP{Hybrids-Paper-Statements:thm:rku-i-E-1}{%
\isa{\isavar{k}\ {\isasymin}\ \isafree{E}\ {\isasymLongrightarrow}\ \isaconst{rku{\isacharunderscore}{\kern0pt}i}\ \isavar{k}\ {\isasymin}\ \isaconst{rku{\isacharunderscore}{\kern0pt}E}\isasep\isanewline%
}%
\SNIP{Hybrids-Paper-Statements:thm:rku-i-E-2}{%
\isavar{k}\ {\isasymin}\ \isafree{E}\ {\isasymLongrightarrow}\ \isaconst{rku{\isacharunderscore}{\kern0pt}T}\ {\isacharparenleft}{\kern0pt}\isaconst{rku{\isacharunderscore}{\kern0pt}i}\ \isavar{k}{\isacharparenright}{\kern0pt}\ {\isacharequal}{\kern0pt}\ \isaconst{rku{\isacharunderscore}{\kern0pt}rn}\ {\isacharparenleft}{\kern0pt}\isaconst{rku{\isacharunderscore}{\kern0pt}Tk}\ \isavar{k}{\isacharparenright}{\kern0pt}\isasep\isanewline%
}%
\SNIP{Hybrids-Paper-Statements:thm:rku-i-E-3}{%
\isavar{k}\ {\isasymin}\ \isafree{E}\ {\isasymLongrightarrow}\ \isaconst{rku{\isacharunderscore}{\kern0pt}ar}\ {\isacharparenleft}{\kern0pt}\isaconst{rku{\isacharunderscore}{\kern0pt}i}\ \isavar{k}{\isacharparenright}{\kern0pt}\ {\isacharequal}{\kern0pt}\ \isafree{ar}\ \isavar{k}\isasep\isanewline%
}%
\SNIP{Hybrids-Paper-Statements:thm:rku-i-E-4}{%
\isavar{k}\ {\isasymin}\ \isafree{E}\ {\isasymLongrightarrow}\ \isaconst{rku{\isacharunderscore}{\kern0pt}lv}\ {\isacharparenleft}{\kern0pt}\isaconst{rku{\isacharunderscore}{\kern0pt}i}\ \isavar{k}{\isacharparenright}{\kern0pt}\ {\isacharequal}{\kern0pt}\ \isafree{lv}\ \isavar{k}}%
}%
\SNIP{Hybrids-Paper-Statements:thm:rku-i-eq-0}{%
\isakeywordONE{thm}\isamarkupfalse%
\ rku{\isacharunderscore}{\kern0pt}i{\isacharunderscore}{\kern0pt}eq%
\isanewline%
}%
\SNIP{Hybrids-Paper-Statements:thm:rku-i-eq-1}{%
\isa{\isavar{k}\ {\isasymin}\ \isafree{E}\ {\isasymLongrightarrow}\ \isaconst{rku{\isacharunderscore}{\kern0pt}i}\ \isavar{k}\ {\isacharequal}{\kern0pt}\ {\isadigit{1}}{\isadigit{0}}{\isadigit{0}}{\isadigit{0}}\ {\isacharplus}{\kern0pt}\ \isaconst{ctriple}\ {\isasymlbrace}\isaconst{rku{\isacharunderscore}{\kern0pt}rn}\ {\isacharparenleft}{\kern0pt}\isaconst{rku{\isacharunderscore}{\kern0pt}Tk}\ \isavar{k}{\isacharparenright}{\kern0pt}{\isasymrbrace}\ {\isacharparenleft}{\kern0pt}\isafree{ar}\ \isavar{k}{\isacharparenright}{\kern0pt}\ {\isasymlangle}\isafree{lv}\ \isavar{k}{\isacharcomma}{\kern0pt}\isavar{k}{\isasymrangle}}%
}%
\SNIP{Hybrids-Paper-Statements:thm:rku-rn-hstepx-0}{%
\isakeywordONE{thm}\isamarkupfalse%
\ rku{\isacharunderscore}{\kern0pt}rn{\isacharunderscore}{\kern0pt}hstepx%
\isanewline%
}%
\SNIP{Hybrids-Paper-Statements:thm:rku-rn-hstepx-1}{%
\isa{\isaconst{hstepx}\ \isafree{E}\ \isavar{c}\ \isavar{c{\isacharprime}{\kern0pt}}\ {\isasymLongrightarrow}\ \isaconst{hstepx}\ \isaconst{rku{\isacharunderscore}{\kern0pt}E}\ {\isacharparenleft}{\kern0pt}\isaconst{rku{\isacharunderscore}{\kern0pt}rn}\ \isavar{c}{\isacharparenright}{\kern0pt}\ {\isacharparenleft}{\kern0pt}\isaconst{rku{\isacharunderscore}{\kern0pt}rn}\ \isavar{c{\isacharprime}{\kern0pt}}{\isacharparenright}{\kern0pt}}%
}%
\SNIP{Hybrids-Paper-Statements:thm:rku-rn-ok-0}{%
\isakeywordONE{thm}\isamarkupfalse%
\ rku{\isacharunderscore}{\kern0pt}rn{\isacharunderscore}{\kern0pt}ok%
\isanewline%
}%
\SNIP{Hybrids-Paper-Statements:thm:rku-rn-ok-1}{%
\isa{{\isasymlbrakk}\isaconst{wftx}\ \isafree{E}\ \isavar{t}{\isacharsemicolon}{\kern0pt}\ \isaconst{sri{\isacharunderscore}{\kern0pt}okE}\ {\isacharparenleft}{\kern0pt}{\isasymlambda}\isabound{j}{\isachardot}{\kern0pt}\ \isafree{lv}\ \isabound{j}\ {\isacharless}{\kern0pt}\ \isavar{L}{\isacharparenright}{\kern0pt}\ \isavar{t}{\isasymrbrakk}\ {\isasymLongrightarrow}\ \isaconst{sri{\isacharunderscore}{\kern0pt}ok}\ \isaconst{rku{\isacharunderscore}{\kern0pt}E}\ {\isacharparenleft}{\kern0pt}{\isasymlambda}\isabound{j}{\isachardot}{\kern0pt}\ \isaconst{rku{\isacharunderscore}{\kern0pt}lv}\ \isabound{j}\ {\isacharless}{\kern0pt}\ \isavar{L}{\isacharparenright}{\kern0pt}\ {\isacharparenleft}{\kern0pt}\isaconst{rku{\isacharunderscore}{\kern0pt}rn}\ \isavar{t}{\isacharparenright}{\kern0pt}}%
}%
\SNIP{Hybrids-Paper-Statements:thm:rku-rn-wfcW-0}{%
\isakeywordONE{thm}\isamarkupfalse%
\ rku{\isacharunderscore}{\kern0pt}rn{\isacharunderscore}{\kern0pt}wfcW%
\isanewline%
}%
\SNIP{Hybrids-Paper-Statements:thm:rku-rn-wfcW-1}{%
\isa{\isaconst{wfcW}\ {\isacharparenleft}{\kern0pt}\isaconst{wftx}\ \isafree{E}{\isacharparenright}{\kern0pt}\ \isavar{{\isasymGamma}}\ {\isasymLongrightarrow}\ \isaconst{wfcW}\ {\isacharparenleft}{\kern0pt}\isaconst{wftx}\ \isaconst{rku{\isacharunderscore}{\kern0pt}E}{\isacharparenright}{\kern0pt}\ {\isacharparenleft}{\kern0pt}\isaconst{rku{\isacharunderscore}{\kern0pt}rn}\ {\isacharbar}{\kern0pt}{\isacharbackquote}{\kern0pt}{\isacharbar}{\kern0pt}\ \isavar{{\isasymGamma}}{\isacharparenright}{\kern0pt}}%
}%
\SNIP{Hybrids-Paper-Statements:thm:rku-rn-wftx-0}{%
\isakeywordONE{thm}\isamarkupfalse%
\ rku{\isacharunderscore}{\kern0pt}rn{\isacharunderscore}{\kern0pt}wftx%
\isanewline%
}%
\SNIP{Hybrids-Paper-Statements:thm:rku-rn-wftx-1}{%
\isa{\isaconst{wftx}\ \isafree{E}\ \isavar{t}\ {\isasymLongrightarrow}\ \isaconst{wftx}\ \isaconst{rku{\isacharunderscore}{\kern0pt}E}\ {\isacharparenleft}{\kern0pt}\isaconst{rku{\isacharunderscore}{\kern0pt}rn}\ \isavar{t}{\isacharparenright}{\kern0pt}}%
}%
\SNIP{Hybrids-Paper-Statements:thm:rku-sim-E-0}{%
\isakeywordONE{thm}\isamarkupfalse%
\ rku{\isacharunderscore}{\kern0pt}sim{\isacharunderscore}{\kern0pt}E%
\isanewline%
}%
\SNIP{Hybrids-Paper-Statements:thm:rku-sim-E-1}{%
\isa{\isaconst{sri{\isacharunderscore}{\kern0pt}E}\ \isavar{P}\ \isavar{{\isasymGamma}}\ \isavar{c}\ {\isasymLongrightarrow}\ \isaconst{sri{\isacharunderscore}{\kern0pt}tab{\isachardot}{\kern0pt}sri{\isacharunderscore}{\kern0pt}E}\ \isaconst{rku{\isacharunderscore}{\kern0pt}E}\ \isaconst{rku{\isacharunderscore}{\kern0pt}ar}\ \isaconst{rku{\isacharunderscore}{\kern0pt}ante}\ {\isacharparenleft}{\kern0pt}\isaconst{rku{\isacharunderscore}{\kern0pt}rnP}\ \isavar{P}{\isacharparenright}{\kern0pt}\ {\isacharparenleft}{\kern0pt}\isaconst{rku{\isacharunderscore}{\kern0pt}rn}\ {\isacharbar}{\kern0pt}{\isacharbackquote}{\kern0pt}{\isacharbar}{\kern0pt}\ \isavar{{\isasymGamma}}{\isacharparenright}{\kern0pt}\ {\isacharparenleft}{\kern0pt}\isaconst{rku{\isacharunderscore}{\kern0pt}rn}\ \isavar{c}{\isacharparenright}{\kern0pt}}%
}%
\SNIP{Hybrids-Paper-Statements:thm:rku-sim-ent-0}{%
\isakeywordONE{thm}\isamarkupfalse%
\ rku{\isacharunderscore}{\kern0pt}sim{\isacharunderscore}{\kern0pt}ent%
\isanewline%
}%
\SNIP{Hybrids-Paper-Statements:thm:rku-sim-ent-1}{%
\isa{\isaconst{prf{\isacharunderscore}{\kern0pt}derives{\isachardot}{\kern0pt}entails}\ {\isacharparenleft}{\kern0pt}\isaconst{sri{\isacharunderscore}{\kern0pt}host{\isachardot}{\kern0pt}sri{\isacharunderscore}{\kern0pt}derives}\ \isafree{E}\ \isafree{ar}\ \isafree{ante}\ \isaconst{sri{\isacharunderscore}{\kern0pt}noX}\ {\isacharparenleft}{\kern0pt}{\isasymlambda}{\isacharunderscore}{\kern0pt}\ {\isacharunderscore}{\kern0pt}{\isachardot}{\kern0pt}\ {\isacharbrackleft}{\kern0pt}{\isacharbrackright}{\kern0pt}{\isacharparenright}{\kern0pt}{\isacharparenright}{\kern0pt}\ \isavar{{\isasymGamma}}\ \isavar{c}\ {\isasymLongrightarrow}\ \isaconst{prf{\isacharunderscore}{\kern0pt}derives{\isachardot}{\kern0pt}entails}\ {\isacharparenleft}{\kern0pt}\isaconst{sri{\isacharunderscore}{\kern0pt}host{\isachardot}{\kern0pt}sri{\isacharunderscore}{\kern0pt}derives}\ \isaconst{rku{\isacharunderscore}{\kern0pt}E}\ \isaconst{rku{\isacharunderscore}{\kern0pt}ar}\ \isaconst{rku{\isacharunderscore}{\kern0pt}ante}\ \isaconst{sri{\isacharunderscore}{\kern0pt}noX}\ {\isacharparenleft}{\kern0pt}{\isasymlambda}{\isacharunderscore}{\kern0pt}\ {\isacharunderscore}{\kern0pt}{\isachardot}{\kern0pt}\ {\isacharbrackleft}{\kern0pt}{\isacharbrackright}{\kern0pt}{\isacharparenright}{\kern0pt}{\isacharparenright}{\kern0pt}\ {\isacharparenleft}{\kern0pt}\isaconst{rku{\isacharunderscore}{\kern0pt}rn}\ {\isacharbar}{\kern0pt}{\isacharbackquote}{\kern0pt}{\isacharbar}{\kern0pt}\ \isavar{{\isasymGamma}}{\isacharparenright}{\kern0pt}\ {\isacharparenleft}{\kern0pt}\isaconst{rku{\isacharunderscore}{\kern0pt}rn}\ \isavar{c}{\isacharparenright}{\kern0pt}}%
}%
\SNIP{Hybrids-Paper-Statements:thm:rku-sim-nind-0}{%
\isakeywordONE{thm}\isamarkupfalse%
\ rku{\isacharunderscore}{\kern0pt}sim{\isacharunderscore}{\kern0pt}nind%
\isanewline%
}%
\SNIP{Hybrids-Paper-Statements:thm:rku-sim-nind-1}{%
\isa{\isaconst{sri{\isacharunderscore}{\kern0pt}nind}\ \isavar{P}\ \isavar{{\isasymGamma}}\ \isavar{c}\ {\isasymLongrightarrow}\ \isaconst{sri{\isacharunderscore}{\kern0pt}tab{\isachardot}{\kern0pt}sri{\isacharunderscore}{\kern0pt}nind}\ \isaconst{rku{\isacharunderscore}{\kern0pt}E}\ {\isacharparenleft}{\kern0pt}\isaconst{rku{\isacharunderscore}{\kern0pt}rnP}\ \isavar{P}{\isacharparenright}{\kern0pt}\ {\isacharparenleft}{\kern0pt}\isaconst{rku{\isacharunderscore}{\kern0pt}rn}\ {\isacharbar}{\kern0pt}{\isacharbackquote}{\kern0pt}{\isacharbar}{\kern0pt}\ \isavar{{\isasymGamma}}{\isacharparenright}{\kern0pt}\ {\isacharparenleft}{\kern0pt}\isaconst{rku{\isacharunderscore}{\kern0pt}rn}\ \isavar{c}{\isacharparenright}{\kern0pt}}%
}%
\SNIP{Hybrids-Paper-Statements:thm:rku-sim-rga-0}{%
\isakeywordONE{thm}\isamarkupfalse%
\ rku{\isacharunderscore}{\kern0pt}sim{\isacharunderscore}{\kern0pt}rga%
\isanewline%
}%
\SNIP{Hybrids-Paper-Statements:thm:rku-sim-rga-1}{%
\isa{\isavar{P}\ {\isasymD}{\isasymlbrakk}\isavar{{\isasymGamma}}\ {\isasymturnstile}\ \isavar{c}{\isasymrbrakk}\ {\isasymLongrightarrow}\ \isaconst{rku{\isacharunderscore}{\kern0pt}rnP}\ \isavar{P}\ {\isasymD}{\isasymlbrakk}\isaconst{rku{\isacharunderscore}{\kern0pt}rn}\ {\isacharbar}{\kern0pt}{\isacharbackquote}{\kern0pt}{\isacharbar}{\kern0pt}\ \isavar{{\isasymGamma}}\ {\isasymturnstile}\ \isaconst{rku{\isacharunderscore}{\kern0pt}rn}\ \isavar{c}{\isasymrbrakk}}%
}%
\SNIP{Hybrids-Paper-Statements:thm:rku-sim-step-0}{%
\isakeywordONE{thm}\isamarkupfalse%
\ rku{\isacharunderscore}{\kern0pt}sim{\isacharunderscore}{\kern0pt}step%
\isanewline%
}%
\SNIP{Hybrids-Paper-Statements:thm:rku-sim-step-1}{%
\isa{\isaconst{sri{\isacharunderscore}{\kern0pt}host{\isachardot}{\kern0pt}sri{\isacharunderscore}{\kern0pt}derives}\ \isafree{E}\ \isafree{ar}\ \isafree{ante}\ \isaconst{sri{\isacharunderscore}{\kern0pt}noX}\ {\isacharparenleft}{\kern0pt}{\isasymlambda}{\isacharunderscore}{\kern0pt}\ {\isacharunderscore}{\kern0pt}{\isachardot}{\kern0pt}\ {\isacharbrackleft}{\kern0pt}{\isacharbrackright}{\kern0pt}{\isacharparenright}{\kern0pt}\ \isavar{P}\ \isavar{{\isasymGamma}}\ \isavar{c}\ {\isasymLongrightarrow}\ \isaconst{sri{\isacharunderscore}{\kern0pt}host{\isachardot}{\kern0pt}sri{\isacharunderscore}{\kern0pt}derives}\ \isaconst{rku{\isacharunderscore}{\kern0pt}E}\ \isaconst{rku{\isacharunderscore}{\kern0pt}ar}\ \isaconst{rku{\isacharunderscore}{\kern0pt}ante}\ \isaconst{sri{\isacharunderscore}{\kern0pt}noX}\ {\isacharparenleft}{\kern0pt}{\isasymlambda}{\isacharunderscore}{\kern0pt}\ {\isacharunderscore}{\kern0pt}{\isachardot}{\kern0pt}\ {\isacharbrackleft}{\kern0pt}{\isacharbrackright}{\kern0pt}{\isacharparenright}{\kern0pt}\ {\isacharparenleft}{\kern0pt}\isaconst{rku{\isacharunderscore}{\kern0pt}rnP}\ \isavar{P}{\isacharparenright}{\kern0pt}\ {\isacharparenleft}{\kern0pt}\isaconst{rku{\isacharunderscore}{\kern0pt}rn}\ {\isacharbar}{\kern0pt}{\isacharbackquote}{\kern0pt}{\isacharbar}{\kern0pt}\ \isavar{{\isasymGamma}}{\isacharparenright}{\kern0pt}\ {\isacharparenleft}{\kern0pt}\isaconst{rku{\isacharunderscore}{\kern0pt}rn}\ \isavar{c}{\isacharparenright}{\kern0pt}}%
}%
\SNIP{Hybrids-Paper-Statements:thm:rku-sim-valid-0}{%
\isakeywordONE{thm}\isamarkupfalse%
\ rku{\isacharunderscore}{\kern0pt}sim{\isacharunderscore}{\kern0pt}valid%
\isanewline%
}%
\SNIP{Hybrids-Paper-Statements:thm:rku-sim-valid-1}{%
\isa{\isaconst{prf{\isacharunderscore}{\kern0pt}derives{\isachardot}{\kern0pt}valid}\ {\isacharparenleft}{\kern0pt}\isaconst{sri{\isacharunderscore}{\kern0pt}host{\isachardot}{\kern0pt}sri{\isacharunderscore}{\kern0pt}derives}\ \isafree{E}\ \isafree{ar}\ \isafree{ante}\ \isaconst{sri{\isacharunderscore}{\kern0pt}noX}\ {\isacharparenleft}{\kern0pt}{\isasymlambda}{\isacharunderscore}{\kern0pt}\ {\isacharunderscore}{\kern0pt}{\isachardot}{\kern0pt}\ {\isacharbrackleft}{\kern0pt}{\isacharbrackright}{\kern0pt}{\isacharparenright}{\kern0pt}{\isacharparenright}{\kern0pt}\ \isavar{P}\ {\isasymLongrightarrow}\ \isaconst{prf{\isacharunderscore}{\kern0pt}derives{\isachardot}{\kern0pt}valid}\ {\isacharparenleft}{\kern0pt}\isaconst{sri{\isacharunderscore}{\kern0pt}host{\isachardot}{\kern0pt}sri{\isacharunderscore}{\kern0pt}derives}\ \isaconst{rku{\isacharunderscore}{\kern0pt}E}\ \isaconst{rku{\isacharunderscore}{\kern0pt}ar}\ \isaconst{rku{\isacharunderscore}{\kern0pt}ante}\ \isaconst{sri{\isacharunderscore}{\kern0pt}noX}\ {\isacharparenleft}{\kern0pt}{\isasymlambda}{\isacharunderscore}{\kern0pt}\ {\isacharunderscore}{\kern0pt}{\isachardot}{\kern0pt}\ {\isacharbrackleft}{\kern0pt}{\isacharbrackright}{\kern0pt}{\isacharparenright}{\kern0pt}{\isacharparenright}{\kern0pt}\ {\isacharparenleft}{\kern0pt}\isaconst{rku{\isacharunderscore}{\kern0pt}rnP}\ \isavar{P}{\isacharparenright}{\kern0pt}}%
}%
\SNIP{Hybrids-Paper-Statements:thm:rku-sim-wft-0}{%
\isakeywordONE{thm}\isamarkupfalse%
\ rku{\isacharunderscore}{\kern0pt}sim{\isacharunderscore}{\kern0pt}wft%
\isanewline%
}%
\SNIP{Hybrids-Paper-Statements:thm:rku-sim-wft-1}{%
\isa{{\isasymlbrakk}\isaconst{prf{\isacharunderscore}{\kern0pt}derives{\isachardot}{\kern0pt}entails}\ {\isacharparenleft}{\kern0pt}\isaconst{sri{\isacharunderscore}{\kern0pt}host{\isachardot}{\kern0pt}sri{\isacharunderscore}{\kern0pt}derives}\ \isafree{E}\ \isafree{ar}\ \isafree{ante}\ \isaconst{sri{\isacharunderscore}{\kern0pt}noX}\ {\isacharparenleft}{\kern0pt}{\isasymlambda}{\isacharunderscore}{\kern0pt}\ {\isacharunderscore}{\kern0pt}{\isachardot}{\kern0pt}\ {\isacharbrackleft}{\kern0pt}{\isacharbrackright}{\kern0pt}{\isacharparenright}{\kern0pt}{\isacharparenright}{\kern0pt}\ {\isasymemptyset}\ \isavar{c}{\isacharsemicolon}{\kern0pt}\ \isaconst{wft}\ \isavar{c}{\isasymrbrakk}\ {\isasymLongrightarrow}\ \isaconst{prf{\isacharunderscore}{\kern0pt}derives{\isachardot}{\kern0pt}entails}\ {\isacharparenleft}{\kern0pt}\isaconst{sri{\isacharunderscore}{\kern0pt}host{\isachardot}{\kern0pt}sri{\isacharunderscore}{\kern0pt}derives}\ \isaconst{rku{\isacharunderscore}{\kern0pt}E}\ \isaconst{rku{\isacharunderscore}{\kern0pt}ar}\ \isaconst{rku{\isacharunderscore}{\kern0pt}ante}\ \isaconst{sri{\isacharunderscore}{\kern0pt}noX}\ {\isacharparenleft}{\kern0pt}{\isasymlambda}{\isacharunderscore}{\kern0pt}\ {\isacharunderscore}{\kern0pt}{\isachardot}{\kern0pt}\ {\isacharbrackleft}{\kern0pt}{\isacharbrackright}{\kern0pt}{\isacharparenright}{\kern0pt}{\isacharparenright}{\kern0pt}\ {\isasymemptyset}\ \isavar{c}}%
}%
\SNIP{Hybrids-Paper-Statements:thm:rku-sim-wrows-0}{%
\isakeywordONE{thm}\isamarkupfalse%
\ rku{\isacharunderscore}{\kern0pt}sim{\isacharunderscore}{\kern0pt}wrows%
\isanewline%
}%
\SNIP{Hybrids-Paper-Statements:thm:rku-sim-wrows-1}{%
\isa{\isaconst{sri{\isacharunderscore}{\kern0pt}wrows}\ \isavar{P}\ \isavar{{\isasymGamma}}\ \isavar{c}\ {\isasymLongrightarrow}\ \isaconst{sri{\isacharunderscore}{\kern0pt}tab{\isachardot}{\kern0pt}sri{\isacharunderscore}{\kern0pt}wrows}\ \isaconst{rku{\isacharunderscore}{\kern0pt}E}\ {\isacharparenleft}{\kern0pt}\isaconst{rku{\isacharunderscore}{\kern0pt}rnP}\ \isavar{P}{\isacharparenright}{\kern0pt}\ {\isacharparenleft}{\kern0pt}\isaconst{rku{\isacharunderscore}{\kern0pt}rn}\ {\isacharbar}{\kern0pt}{\isacharbackquote}{\kern0pt}{\isacharbar}{\kern0pt}\ \isavar{{\isasymGamma}}{\isacharparenright}{\kern0pt}\ {\isacharparenleft}{\kern0pt}\isaconst{rku{\isacharunderscore}{\kern0pt}rn}\ \isavar{c}{\isacharparenright}{\kern0pt}}%
}%
\SNIP{Hybrids-Paper-Statements:thm:rku-xfer-I-0}{%
\isakeywordONE{thm}\isamarkupfalse%
\ rku{\isacharunderscore}{\kern0pt}xfer{\isacharunderscore}{\kern0pt}I%
\isanewline%
}%
\SNIP{Hybrids-Paper-Statements:thm:rku-xfer-I-1}{%
\isa{\isaconst{sri{\isacharunderscore}{\kern0pt}I}\ \isavar{P}\ \isavar{{\isasymGamma}}\ \isavar{c}\ {\isasymLongrightarrow}\ \isaconst{sri{\isacharunderscore}{\kern0pt}tab{\isachardot}{\kern0pt}sri{\isacharunderscore}{\kern0pt}I}\ \isaconst{rku{\isacharunderscore}{\kern0pt}E}\ \isaconst{rku{\isacharunderscore}{\kern0pt}ar}\ \isaconst{rku{\isacharunderscore}{\kern0pt}ante}\ {\isacharparenleft}{\kern0pt}\isaconst{rku{\isacharunderscore}{\kern0pt}rnP}\ \isavar{P}{\isacharparenright}{\kern0pt}\ {\isacharparenleft}{\kern0pt}\isaconst{rku{\isacharunderscore}{\kern0pt}rn}\ {\isacharbar}{\kern0pt}{\isacharbackquote}{\kern0pt}{\isacharbar}{\kern0pt}\ \isavar{{\isasymGamma}}{\isacharparenright}{\kern0pt}\ {\isacharparenleft}{\kern0pt}\isaconst{rku{\isacharunderscore}{\kern0pt}rn}\ \isavar{c}{\isacharparenright}{\kern0pt}}%
}%
\SNIP{Hybrids-Paper-Statements:thm:sri-ante-lv-num-0}{%
\isakeywordONE{thm}\isamarkupfalse%
\ sri{\isacharunderscore}{\kern0pt}ante{\isacharunderscore}{\kern0pt}lv{\isacharunderscore}{\kern0pt}num%
\isanewline%
}%
\SNIP{Hybrids-Paper-Statements:thm:sri-ante-lv-num-1}{%
\isa{{\isasymlbrakk}\isavar{k}\ {\isasymin}\ \isafree{E}{\isacharsemicolon}{\kern0pt}\ \isaconst{length}\ \isavar{ns}\ {\isacharequal}{\kern0pt}\ \isafree{ar}\ \isavar{k}{\isasymrbrakk}\ {\isasymLongrightarrow}\ \isaconst{sri{\isacharunderscore}{\kern0pt}okE}\ {\isacharparenleft}{\kern0pt}{\isasymlambda}\isabound{j}{\isachardot}{\kern0pt}\ \isafree{lv}\ \isabound{j}\ {\isacharless}{\kern0pt}\ \isafree{lv}\ \isavar{k}{\isacharparenright}{\kern0pt}\ {\isacharparenleft}{\kern0pt}\isafree{ante}\ \isavar{k}\ {\isacharparenleft}{\kern0pt}\isaconst{map}\ \isaconst{trm{\isacharunderscore}{\kern0pt}num}\ \isavar{ns}{\isacharparenright}{\kern0pt}{\isacharparenright}{\kern0pt}}%
}%
\SNIP{Hybrids-Paper-Statements:context:rga+15-0}{%
\isakeywordONE{context}\isamarkupfalse%
\ rga%
}%
\SNIP{Hybrids-Paper-Statements:thm:cmp-correct-num-0}{%
\isakeywordONE{thm}\isamarkupfalse%
\ cmp{\isacharunderscore}{\kern0pt}correct{\isacharunderscore}{\kern0pt}num%
\isanewline%
}%
\SNIP{Hybrids-Paper-Statements:thm:cmp-correct-num-1}{%
\isa{{\isasymexists}\isabound{s}{\isachardot}{\kern0pt}\ \isaconst{osr}\ \isabound{s}\ {\isacharparenleft}{\kern0pt}\isaconst{cmp}\ \isavar{f}\ \isactrlbold {\isasymcdot}\ {\isacharparenleft}{\kern0pt}\isactrlbold n\isavar{x}{\isacharparenright}{\kern0pt}\ \isactrlbold {\isasymcdot}\ {\isacharparenleft}{\kern0pt}\isactrlbold n\isavar{y}{\isacharparenright}{\kern0pt}{\isacharparenright}{\kern0pt}\ {\isacharparenleft}{\kern0pt}\isaconst{pr{\isadigit{2}}fi}\ \isavar{f}\ \isavar{x}\ \isavar{y}{\isacharparenright}{\kern0pt}}%
}%
\SNIP{Hybrids-Paper-Statements:thm:compl-diagK-iff-0}{%
\isakeywordONE{thm}\isamarkupfalse%
\ compl{\isacharunderscore}{\kern0pt}diagK{\isacharunderscore}{\kern0pt}iff%
\isanewline%
}%
\SNIP{Hybrids-Paper-Statements:thm:compl-diagK-iff-1}{%
\isa{{\isacharparenleft}{\kern0pt}\isavar{x}\ {\isasymin}\ {\isacharminus}{\kern0pt}\ \isaconst{diagK}{\isacharparenright}{\kern0pt}\ {\isacharequal}{\kern0pt}\ {\isacharparenleft}{\kern0pt}{\isasymforall}\isabound{n}{\isachardot}{\kern0pt}\ \isaconst{sfApp}\ {\isasymlangle}\isavar{x}{\isacharcomma}{\kern0pt}\isavar{x}{\isasymrangle}\ \isabound{n}\ {\isacharequal}{\kern0pt}\ {\isadigit{0}}{\isacharparenright}{\kern0pt}}%
}%
\SNIP{Hybrids-Paper-Statements:thm:gd-all-0}{%
\isakeywordONE{thm}\isamarkupfalse%
\ gd{\isacharunderscore}{\kern0pt}all%
\isanewline%
}%
\SNIP{Hybrids-Paper-Statements:thm:gd-all-1}{%
\isa{\isaconst{sri{\isacharunderscore}{\kern0pt}gd}\ \isavar{slt}\ \isavar{sR}\ \isavar{E}\ \isavar{rk}\ \isavar{ar}\ \isavar{r{\isadigit{0}}{\isachardot}{\kern0pt}{\isadigit{0}}}\ \isavar{{\isasymbeta}}\ {\isacharparenleft}{\kern0pt}\isaconst{insert}\ {\isadigit{0}}\ {\isacharparenleft}{\kern0pt}\isaconst{Suc}\ {\isacharbackquote}{\kern0pt}\ \isavar{N}{\isacharparenright}{\kern0pt}{\isacharparenright}{\kern0pt}\ {\isacharparenleft}{\kern0pt}\isaconst{Suc}\ {\isacharbackquote}{\kern0pt}\ \isavar{M}{\isacharparenright}{\kern0pt}\ \isavar{b}\ {\isasymLongrightarrow}\ \isaconst{sri{\isacharunderscore}{\kern0pt}gd}\ \isavar{slt}\ \isavar{sR}\ \isavar{E}\ \isavar{rk}\ \isavar{ar}\ \isavar{r{\isadigit{0}}{\isachardot}{\kern0pt}{\isadigit{0}}}\ \isavar{{\isasymbeta}}\ \isavar{N}\ \isavar{M}\ {\isacharparenleft}{\kern0pt}\isactrlbold A\ \isactrlbold {\isasymcdot}\ {\isacharparenleft}{\kern0pt}\isactrlbold {\isasymlambda}\isavar{b}{\isacharparenright}{\kern0pt}{\isacharparenright}{\kern0pt}}%
}%
\SNIP{Hybrids-Paper-Statements:thm:gd-eq-0}{%
\isakeywordONE{thm}\isamarkupfalse%
\ gd{\isacharunderscore}{\kern0pt}eq%
\isanewline%
}%
\SNIP{Hybrids-Paper-Statements:thm:gd-eq-1}{%
\isa{{\isasymlbrakk}\isavar{x}\ {\isasymin}\ \isavar{N}{\isacharsemicolon}{\kern0pt}\ \isaconst{sri{\isacharunderscore}{\kern0pt}low}\ {\isacharparenleft}{\kern0pt}\isavar{slt}\ \isavar{r{\isadigit{0}}{\isachardot}{\kern0pt}{\isadigit{0}}}{\isacharparenright}{\kern0pt}\ \isavar{{\isasymbeta}}\ \isavar{M}\ \isavar{a}{\isacharsemicolon}{\kern0pt}\ \isaconst{sri{\isacharunderscore}{\kern0pt}gd}\ \isavar{slt}\ \isavar{sR}\ \isavar{E}\ \isavar{rk}\ \isavar{ar}\ \isavar{r{\isadigit{0}}{\isachardot}{\kern0pt}{\isadigit{0}}}\ \isavar{{\isasymbeta}}\ \isavar{N}\ {\isacharparenleft}{\kern0pt}\isaconst{insert}\ \isavar{x}\ \isavar{M}{\isacharparenright}{\kern0pt}\ \isavar{t}{\isasymrbrakk}\ {\isasymLongrightarrow}\ \isaconst{sri{\isacharunderscore}{\kern0pt}gd}\ \isavar{slt}\ \isavar{sR}\ \isavar{E}\ \isavar{rk}\ \isavar{ar}\ \isavar{r{\isadigit{0}}{\isachardot}{\kern0pt}{\isadigit{0}}}\ \isavar{{\isasymbeta}}\ \isavar{N}\ \isavar{M}\ {\isacharparenleft}{\kern0pt}\isactrlbold {\isasymnot}\isaconst{trmVar}\ \isavar{x}\ \isactrlbold {\isacharequal}{\kern0pt}\ \isavar{a}\ \isactrlbold {\isasymor}\ \isavar{t}{\isacharparenright}{\kern0pt}}%
}%
\SNIP{Hybrids-Paper-Statements:thm:gd-eqn-0}{%
\isakeywordONE{thm}\isamarkupfalse%
\ gd{\isacharunderscore}{\kern0pt}eqn%
\isanewline%
}%
\SNIP{Hybrids-Paper-Statements:thm:gd-eqn-1}{%
\isa{\isavar{m}\ {\isasymnoteq}\ \isavar{n}\ {\isasymor}\ \isaconst{sri{\isacharunderscore}{\kern0pt}gd}\ \isavar{slt}\ \isavar{sR}\ \isavar{E}\ \isavar{rk}\ \isavar{ar}\ \isavar{r{\isadigit{0}}{\isachardot}{\kern0pt}{\isadigit{0}}}\ \isavar{{\isasymbeta}}\ \isavar{N}\ \isavar{M}\ \isavar{t}\ {\isasymLongrightarrow}\ \isaconst{sri{\isacharunderscore}{\kern0pt}gd}\ \isavar{slt}\ \isavar{sR}\ \isavar{E}\ \isavar{rk}\ \isavar{ar}\ \isavar{r{\isadigit{0}}{\isachardot}{\kern0pt}{\isadigit{0}}}\ \isavar{{\isasymbeta}}\ \isavar{N}\ \isavar{M}\ {\isacharparenleft}{\kern0pt}\isactrlbold {\isasymnot}\isactrlbold n\isavar{m}\ \isactrlbold {\isacharequal}{\kern0pt}\ \isactrlbold n\isavar{n}\ \isactrlbold {\isasymor}\ \isavar{t}{\isacharparenright}{\kern0pt}}%
}%
\SNIP{Hybrids-Paper-Statements:thm:gd-eqs-0}{%
\isakeywordONE{thm}\isamarkupfalse%
\ gd{\isacharunderscore}{\kern0pt}eqs%
\isanewline%
}%
\SNIP{Hybrids-Paper-Statements:thm:gd-eqs-1}{%
\isa{{\isasymlbrakk}\isavar{y}\ {\isasymin}\ \isavar{M}{\isacharsemicolon}{\kern0pt}\ {\isasymnot}\ \isavar{slt}\ \isavar{r{\isadigit{0}}{\isachardot}{\kern0pt}{\isadigit{0}}}\ \isavar{m}\ \isavar{{\isasymbeta}}\ {\isasymor}\ \isaconst{sri{\isacharunderscore}{\kern0pt}gd}\ \isavar{slt}\ \isavar{sR}\ \isavar{E}\ \isavar{rk}\ \isavar{ar}\ \isavar{r{\isadigit{0}}{\isachardot}{\kern0pt}{\isadigit{0}}}\ \isavar{{\isasymbeta}}\ \isavar{N}\ \isavar{M}\ \isavar{t}{\isasymrbrakk}\ {\isasymLongrightarrow}\ \isaconst{sri{\isacharunderscore}{\kern0pt}gd}\ \isavar{slt}\ \isavar{sR}\ \isavar{E}\ \isavar{rk}\ \isavar{ar}\ \isavar{r{\isadigit{0}}{\isachardot}{\kern0pt}{\isadigit{0}}}\ \isavar{{\isasymbeta}}\ \isavar{N}\ \isavar{M}\ {\isacharparenleft}{\kern0pt}\isactrlbold {\isasymnot}\isactrlbold n\isavar{m}\ \isactrlbold {\isacharequal}{\kern0pt}\ \isaconst{trmVar}\ \isavar{y}\ \isactrlbold {\isasymor}\ \isavar{t}{\isacharparenright}{\kern0pt}}%
}%
\SNIP{Hybrids-Paper-Statements:thm:gd-inst-0}{%
\isakeywordONE{thm}\isamarkupfalse%
\ gd{\isacharunderscore}{\kern0pt}inst%
\isanewline%
}%
\SNIP{Hybrids-Paper-Statements:thm:gd-inst-1}{%
\isa{\isaconst{sri{\isacharunderscore}{\kern0pt}gd}\ \isavar{slt}\ \isavar{sR}\ \isavar{E}\ \isavar{rk}\ \isavar{ar}\ \isavar{r{\isadigit{0}}{\isachardot}{\kern0pt}{\isadigit{0}}}\ \isavar{{\isasymbeta}}\ {\isacharparenleft}{\kern0pt}\isaconst{insert}\ {\isadigit{0}}\ {\isacharparenleft}{\kern0pt}\isaconst{Suc}\ {\isacharbackquote}{\kern0pt}\ \isavar{N}{\isacharparenright}{\kern0pt}{\isacharparenright}{\kern0pt}\ {\isacharparenleft}{\kern0pt}\isaconst{Suc}\ {\isacharbackquote}{\kern0pt}\ \isavar{M}{\isacharparenright}{\kern0pt}\ \isavar{b}\ {\isasymLongrightarrow}\ \isaconst{sri{\isacharunderscore}{\kern0pt}gd}\ \isavar{slt}\ \isavar{sR}\ \isavar{E}\ \isavar{rk}\ \isavar{ar}\ \isavar{r{\isadigit{0}}{\isachardot}{\kern0pt}{\isadigit{0}}}\ \isavar{{\isasymbeta}}\ \isavar{N}\ \isavar{M}\ {\isacharparenleft}{\kern0pt}{\isacharparenleft}{\kern0pt}\isactrlbold {\isasymlambda}\isavar{b}{\isacharparenright}{\kern0pt}\ \isactrlbold {\isasymcdot}\ {\isacharparenleft}{\kern0pt}\isactrlbold n\isavar{n}{\isacharparenright}{\kern0pt}{\isacharparenright}{\kern0pt}}%
}%
\SNIP{Hybrids-Paper-Statements:thm:gd-lt-0}{%
\isakeywordONE{thm}\isamarkupfalse%
\ gd{\isacharunderscore}{\kern0pt}lt%
\isanewline%
}%
\SNIP{Hybrids-Paper-Statements:thm:gd-lt-1}{%
\isa{{\isasymlbrakk}\isavar{x}\ {\isasymin}\ \isavar{N}{\isacharsemicolon}{\kern0pt}\ \isaconst{sri{\isacharunderscore}{\kern0pt}gd}\ \isavar{slt}\ \isavar{sR}\ \isavar{E}\ \isavar{rk}\ \isavar{ar}\ \isavar{r{\isadigit{0}}{\isachardot}{\kern0pt}{\isadigit{0}}}\ \isavar{{\isasymbeta}}\ \isavar{N}\ {\isacharparenleft}{\kern0pt}\isaconst{insert}\ \isavar{x}\ \isavar{M}{\isacharparenright}{\kern0pt}\ \isavar{t}{\isasymrbrakk}\ {\isasymLongrightarrow}\ \isaconst{sri{\isacharunderscore}{\kern0pt}gd}\ \isavar{slt}\ \isavar{sR}\ \isavar{E}\ \isavar{rk}\ \isavar{ar}\ \isavar{r{\isadigit{0}}{\isachardot}{\kern0pt}{\isadigit{0}}}\ \isavar{{\isasymbeta}}\ \isavar{N}\ \isavar{M}\ {\isacharparenleft}{\kern0pt}\isactrlbold {\isasymnot}\isavar{sR}\ \isavar{r{\isadigit{0}}{\isachardot}{\kern0pt}{\isadigit{0}}}\ \isactrlbold {\isasymcdot}\ \isaconst{trmVar}\ \isavar{x}\ \isactrlbold {\isasymcdot}\ {\isacharparenleft}{\kern0pt}\isactrlbold n\isavar{{\isasymbeta}}{\isacharparenright}{\kern0pt}\ \isactrlbold {\isasymor}\ \isavar{t}{\isacharparenright}{\kern0pt}}%
}%
\SNIP{Hybrids-Paper-Statements:thm:gd-ltn-0}{%
\isakeywordONE{thm}\isamarkupfalse%
\ gd{\isacharunderscore}{\kern0pt}ltn%
\isanewline%
}%
\SNIP{Hybrids-Paper-Statements:thm:gd-ltn-1}{%
\isa{{\isasymnot}\ \isavar{slt}\ \isavar{r{\isadigit{0}}{\isachardot}{\kern0pt}{\isadigit{0}}}\ \isavar{n}\ \isavar{{\isasymbeta}}\ {\isasymor}\ \isaconst{sri{\isacharunderscore}{\kern0pt}gd}\ \isavar{slt}\ \isavar{sR}\ \isavar{E}\ \isavar{rk}\ \isavar{ar}\ \isavar{r{\isadigit{0}}{\isachardot}{\kern0pt}{\isadigit{0}}}\ \isavar{{\isasymbeta}}\ \isavar{N}\ \isavar{M}\ \isavar{t}\ {\isasymLongrightarrow}\ \isaconst{sri{\isacharunderscore}{\kern0pt}gd}\ \isavar{slt}\ \isavar{sR}\ \isavar{E}\ \isavar{rk}\ \isavar{ar}\ \isavar{r{\isadigit{0}}{\isachardot}{\kern0pt}{\isadigit{0}}}\ \isavar{{\isasymbeta}}\ \isavar{N}\ \isavar{M}\ {\isacharparenleft}{\kern0pt}\isactrlbold {\isasymnot}\isavar{sR}\ \isavar{r{\isadigit{0}}{\isachardot}{\kern0pt}{\isadigit{0}}}\ \isactrlbold {\isasymcdot}\ {\isacharparenleft}{\kern0pt}\isactrlbold n\isavar{n}{\isacharparenright}{\kern0pt}\ \isactrlbold {\isasymcdot}\ {\isacharparenleft}{\kern0pt}\isactrlbold n\isavar{{\isasymbeta}}{\isacharparenright}{\kern0pt}\ \isactrlbold {\isasymor}\ \isavar{t}{\isacharparenright}{\kern0pt}}%
}%
\SNIP{Hybrids-Paper-Statements:thm:gd-opr-0}{%
\isakeywordONE{thm}\isamarkupfalse%
\ gd{\isacharunderscore}{\kern0pt}opr%
\isanewline%
}%
\SNIP{Hybrids-Paper-Statements:thm:gd-opr-1}{%
\isa{{\isasymlbrakk}\isavar{op}\ {\isasymin}\ \isavar{E}\ {\isasymlongrightarrow}\ \isavar{rk}\ \isavar{op}\ {\isacharless}{\kern0pt}\ \isavar{r{\isadigit{0}}{\isachardot}{\kern0pt}{\isadigit{0}}}{\isacharsemicolon}{\kern0pt}\ {\isasymforall}\isabound{t}{\isasymin}\isaconst{set}\ \isavar{ts}{\isachardot}{\kern0pt}\ \isaconst{sri{\isacharunderscore}{\kern0pt}gd}\ \isavar{slt}\ \isavar{sR}\ \isavar{E}\ \isavar{rk}\ \isavar{ar}\ \isavar{r{\isadigit{0}}{\isachardot}{\kern0pt}{\isadigit{0}}}\ \isavar{{\isasymbeta}}\ {\isacharparenleft}{\kern0pt}\isaconst{sri{\isacharunderscore}{\kern0pt}shs}\ \isavar{nb}\ \isavar{N}{\isacharparenright}{\kern0pt}\ {\isacharparenleft}{\kern0pt}\isaconst{sri{\isacharunderscore}{\kern0pt}shs}\ \isavar{nb}\ \isavar{M}{\isacharparenright}{\kern0pt}\ \isabound{t}{\isasymrbrakk}\ {\isasymLongrightarrow}\ \isaconst{sri{\isacharunderscore}{\kern0pt}gd}\ \isavar{slt}\ \isavar{sR}\ \isavar{E}\ \isavar{rk}\ \isavar{ar}\ \isavar{r{\isadigit{0}}{\isachardot}{\kern0pt}{\isadigit{0}}}\ \isavar{{\isasymbeta}}\ \isavar{N}\ \isavar{M}\ {\isacharparenleft}{\kern0pt}\isaconst{trmOpr}\ \isavar{op}\ \isavar{nb}\ \isavar{ts}{\isacharparenright}{\kern0pt}}%
}%
\SNIP{Hybrids-Paper-Statements:thm:gd-sp-0}{%
\isakeywordONE{thm}\isamarkupfalse%
\ gd{\isacharunderscore}{\kern0pt}sp%
\isanewline%
}%
\SNIP{Hybrids-Paper-Statements:thm:gd-sp-1}{%
\isa{{\isasymlbrakk}\isavar{j}\ {\isasymin}\ \isavar{E}{\isacharsemicolon}{\kern0pt}\ \isavar{rk}\ \isavar{j}\ {\isacharequal}{\kern0pt}\ \isavar{r{\isadigit{0}}{\isachardot}{\kern0pt}{\isadigit{0}}}{\isacharsemicolon}{\kern0pt}\ {\isadigit{0}}\ {\isacharless}{\kern0pt}\ \isavar{ar}\ \isavar{j}{\isacharsemicolon}{\kern0pt}\ \isaconst{sri{\isacharunderscore}{\kern0pt}low}\ {\isacharparenleft}{\kern0pt}\isavar{slt}\ \isavar{r{\isadigit{0}}{\isachardot}{\kern0pt}{\isadigit{0}}}{\isacharparenright}{\kern0pt}\ \isavar{{\isasymbeta}}\ \isavar{M}\ \isavar{a}{\isasymrbrakk}\ {\isasymLongrightarrow}\ \isaconst{sri{\isacharunderscore}{\kern0pt}gd}\ \isavar{slt}\ \isavar{sR}\ \isavar{E}\ \isavar{rk}\ \isavar{ar}\ \isavar{r{\isadigit{0}}{\isachardot}{\kern0pt}{\isadigit{0}}}\ \isavar{{\isasymbeta}}\ \isavar{N}\ \isavar{M}\ {\isacharparenleft}{\kern0pt}\isaconst{trmOpr}\ \isavar{j}\ {\isadigit{0}}\ {\isacharbrackleft}{\kern0pt}{\isacharbrackright}{\kern0pt}\ \isactrlbold {\isasymcdot}\ \isavar{a}{\isacharparenright}{\kern0pt}}%
}%
\SNIP{Hybrids-Paper-Statements:thm:gd-var-0}{%
\isakeywordONE{thm}\isamarkupfalse%
\ gd{\isacharunderscore}{\kern0pt}var%
\isanewline%
}%
\SNIP{Hybrids-Paper-Statements:thm:gd-var-1}{%
\isa{\isaconst{sri{\isacharunderscore}{\kern0pt}gd}\ \isavar{slt}\ \isavar{sR}\ \isavar{E}\ \isavar{rk}\ \isavar{ar}\ \isavar{r{\isadigit{0}}{\isachardot}{\kern0pt}{\isadigit{0}}}\ \isavar{{\isasymbeta}}\ \isavar{N}\ \isavar{M}\ {\isacharparenleft}{\kern0pt}\isaconst{trmVar}\ \isavar{x}{\isacharparenright}{\kern0pt}}%
}%
\SNIP{Hybrids-Paper-Statements:thm:gmkC-wft-0}{%
\isakeywordONE{thm}\isamarkupfalse%
\ gmkC{\isacharunderscore}{\kern0pt}wft%
\isanewline%
}%
\SNIP{Hybrids-Paper-Statements:thm:gmkC-wft-1}{%
\isa{{\isasymforall}\isabound{e}{\isasymin}\isaconst{set}\ \isavar{{\isasymrho}}{\isachardot}{\kern0pt}\ \isaconst{wft}\ \isabound{e}\ {\isasymLongrightarrow}\ \isaconst{wft}\ {\isacharparenleft}{\kern0pt}\isaconst{gmkC}\ \isavar{t}\ \isavar{{\isasymrho}}{\isacharparenright}{\kern0pt}}%
}%
\SNIP{Hybrids-Paper-Statements:thm:grk-C-N0-0}{%
\isakeywordONE{thm}\isamarkupfalse%
\ grk{\isacharunderscore}{\kern0pt}C{\isacharunderscore}{\kern0pt}N{\isadigit{0}}%
\isanewline%
}%
\SNIP{Hybrids-Paper-Statements:thm:grk-C-N0-1}{%
\isa{\isaconst{grk{\isacharunderscore}{\kern0pt}ent}\ \isavar{{\isasymTheta}}\ {\isacharparenleft}{\kern0pt}\isaconst{gmkC}\ \isavar{t}\ {\isacharbrackleft}{\kern0pt}{\isacharbrackright}{\kern0pt}\ \isactrlbold N{\isacharparenright}{\kern0pt}}%
}%
\SNIP{Hybrids-Paper-Statements:thm:grk-N01-E0-0}{%
\isakeywordONE{thm}\isamarkupfalse%
\ grk{\isacharunderscore}{\kern0pt}N{\isadigit{0}}{\isadigit{1}}{\isacharunderscore}{\kern0pt}E{\isadigit{0}}%
\isanewline%
}%
\SNIP{Hybrids-Paper-Statements:thm:grk-N01-E0-1}{%
\isa{{\isasymlbrakk}\isaconst{grk{\isacharunderscore}{\kern0pt}ent}\ \isavar{{\isasymTheta}}\ {\isacharparenleft}{\kern0pt}\isaconst{dper}\ \isaconst{DN}\ {\isacharparenleft}{\kern0pt}\isaconst{cmNum}\ \isactrlbold {\isadigit{0}}{\isacharparenright}{\kern0pt}\ {\isacharparenleft}{\kern0pt}\isaconst{cmApp}\ \isaconst{cmSuc}\ {\isacharparenleft}{\kern0pt}\isaconst{cmNum}\ \isactrlbold {\isadigit{0}}{\isacharparenright}{\kern0pt}{\isacharparenright}{\kern0pt}{\isacharparenright}{\kern0pt}{\isacharsemicolon}{\kern0pt}\ \isaconst{wftx}\ \isaconst{grk{\isacharunderscore}{\kern0pt}E}\ \isavar{c}{\isasymrbrakk}\ {\isasymLongrightarrow}\ \isaconst{grk{\isacharunderscore}{\kern0pt}ent}\ \isavar{{\isasymTheta}}\ \isavar{c}}%
}%
\SNIP{Hybrids-Paper-Statements:thm:grk-PiFin0-rel-0}{%
\isakeywordONE{thm}\isamarkupfalse%
\ grk{\isacharunderscore}{\kern0pt}PiFin{\isadigit{0}}{\isacharunderscore}{\kern0pt}rel%
\isanewline%
}%
\SNIP{Hybrids-Paper-Statements:thm:grk-PiFin0-rel-1}{%
\isa{{\isasymlbrakk}\isaconst{wftx}\ \isaconst{grk{\isacharunderscore}{\kern0pt}E}\ \isavar{z}{\isacharsemicolon}{\kern0pt}\ \isaconst{wftx}\ \isaconst{grk{\isacharunderscore}{\kern0pt}E}\ \isavar{z{\isacharprime}{\kern0pt}}{\isasymrbrakk}\ {\isasymLongrightarrow}\ \isaconst{grk{\isacharunderscore}{\kern0pt}ent}\ \isavar{{\isasymTheta}}\ {\isacharparenleft}{\kern0pt}\isaconst{rim{\isacharunderscore}{\kern0pt}per}\ \isaconst{grk{\isacharunderscore}{\kern0pt}imp}\ {\isacharparenleft}{\kern0pt}\isaconst{gmsPi}\ {\isacharparenleft}{\kern0pt}\isaconst{gmsFin}\ {\isadigit{0}}{\isacharparenright}{\kern0pt}\ {\isacharparenleft}{\kern0pt}\isaconst{gmsFin}\ {\isadigit{0}}{\isacharparenright}{\kern0pt}{\isacharparenright}{\kern0pt}\ \isaconst{gmsV}\ {\isacharbrackleft}{\kern0pt}{\isacharbrackright}{\kern0pt}\ \isavar{z}\ \isavar{z{\isacharprime}{\kern0pt}}{\isacharparenright}{\kern0pt}}%
}%
\SNIP{Hybrids-Paper-Statements:thm:grk-Rel-closed-0}{%
\isakeywordONE{thm}\isamarkupfalse%
\ grk{\isacharunderscore}{\kern0pt}Rel{\isacharunderscore}{\kern0pt}closed%
\isanewline%
}%
\SNIP{Hybrids-Paper-Statements:thm:grk-Rel-closed-1}{%
\isa{\isaconst{rim{\isacharunderscore}{\kern0pt}host{\isachardot}{\kern0pt}rim{\isacharunderscore}{\kern0pt}Rel}\ \isaconst{grk{\isacharunderscore}{\kern0pt}ent}\ \isaconst{grk{\isacharunderscore}{\kern0pt}imp}\ \isavar{{\isasymTheta}}\ {\isacharbrackleft}{\kern0pt}{\isacharbrackright}{\kern0pt}\ \isaconst{gmsV}\ {\isacharbrackleft}{\kern0pt}{\isacharbrackright}{\kern0pt}\ \isaconst{gmsV}\ {\isacharbrackleft}{\kern0pt}{\isacharbrackright}{\kern0pt}}%
}%
\SNIP{Hybrids-Paper-Statements:thm:grk-anteC-ante-0}{%
\isakeywordONE{thm}\isamarkupfalse%
\ grk{\isacharunderscore}{\kern0pt}anteC{\isacharunderscore}{\kern0pt}ante%
\isanewline%
}%
\SNIP{Hybrids-Paper-Statements:thm:grk-anteC-ante-1}{%
\isa{{\isasymlbrakk}\isavar{k}\ {\isasymin}\ \isaconst{grk{\isacharunderscore}{\kern0pt}E}{\isacharsemicolon}{\kern0pt}\ \isaconst{length}\ \isavar{ts}\ {\isacharequal}{\kern0pt}\ \isaconst{grk{\isacharunderscore}{\kern0pt}ar}\ \isavar{k}{\isasymrbrakk}\ {\isasymLongrightarrow}\ \isaconst{grk{\isacharunderscore}{\kern0pt}anteC}\ \isavar{k}\ {\isasymlbrace}\isavar{ts}{\isasymrbrace}\ {\isacharequal}{\kern0pt}\ {\isasymlbrace}\isaconst{grk{\isacharunderscore}{\kern0pt}ante}\ \isavar{k}\ \isavar{ts}{\isasymrbrace}}%
}%
\SNIP{Hybrids-Paper-Statements:thm:grk-ante-slots-0}{%
\isakeywordONE{thm}\isamarkupfalse%
\ grk{\isacharunderscore}{\kern0pt}ante{\isacharunderscore}{\kern0pt}slots%
\isanewline%
}%
\SNIP{Hybrids-Paper-Statements:thm:grk-ante-slots-1}{%
\isa{\isaconst{grk{\isacharunderscore}{\kern0pt}ante}\ {\isacharparenleft}{\kern0pt}\isaconst{grk{\isacharunderscore}{\kern0pt}enc}\ {\isacharparenleft}{\kern0pt}\isavar{D}{\isacharcomma}{\kern0pt}\ \isavar{n}{\isacharparenright}{\kern0pt}{\isacharparenright}{\kern0pt}\ {\isacharparenleft}{\kern0pt}\isavar{x}\ {\isacharhash}{\kern0pt}\ \isavar{x{\isacharprime}{\kern0pt}}\ {\isacharhash}{\kern0pt}\ \isavar{w}\ {\isacharhash}{\kern0pt}\ \isavar{es}{\isacharparenright}{\kern0pt}\ {\isacharequal}{\kern0pt}\ \isaconst{rim{\isacharunderscore}{\kern0pt}hyp}\ \isaconst{grk{\isacharunderscore}{\kern0pt}imp}\ \isavar{D}\ \isaconst{gmsV}\ \isavar{es}\ \isavar{x}\ \isavar{x{\isacharprime}{\kern0pt}}\ \isavar{w}}%
}%
\SNIP{Hybrids-Paper-Statements:thm:grk-arC-ar-0}{%
\isakeywordONE{thm}\isamarkupfalse%
\ grk{\isacharunderscore}{\kern0pt}arC{\isacharunderscore}{\kern0pt}ar%
\isanewline%
}%
\SNIP{Hybrids-Paper-Statements:thm:grk-arC-ar-1}{%
\isa{\isavar{k}\ {\isasymin}\ \isaconst{grk{\isacharunderscore}{\kern0pt}E}\ {\isasymLongrightarrow}\ \isaconst{grk{\isacharunderscore}{\kern0pt}arC}\ \isavar{k}\ \isavar{y}\ {\isacharequal}{\kern0pt}\ \isaconst{grk{\isacharunderscore}{\kern0pt}ar}\ \isavar{k}}%
}%
\SNIP{Hybrids-Paper-Statements:thm:grk-closed-El-0}{%
\isakeywordONE{thm}\isamarkupfalse%
\ grk{\isacharunderscore}{\kern0pt}closed{\isacharunderscore}{\kern0pt}El%
\isanewline%
}%
\SNIP{Hybrids-Paper-Statements:thm:grk-closed-El-1}{%
\isa{\isaconst{gml{\isacharunderscore}{\kern0pt}der}\ {\isacharparenleft}{\kern0pt}\isaconst{JEl}\ {\isacharbrackleft}{\kern0pt}{\isacharbrackright}{\kern0pt}\ \isavar{c}\ \isavar{A}{\isacharparenright}{\kern0pt}\ {\isasymLongrightarrow}\ \isaconst{grk{\isacharunderscore}{\kern0pt}ent}\ {\isasymemptyset}\ {\isacharparenleft}{\kern0pt}\isaconst{rim{\isacharunderscore}{\kern0pt}per}\ \isaconst{grk{\isacharunderscore}{\kern0pt}imp}\ {\isacharparenleft}{\kern0pt}\isaconst{gms{\isacharunderscore}{\kern0pt}erT}\ \isavar{A}{\isacharparenright}{\kern0pt}\ \isaconst{gmsV}\ {\isacharbrackleft}{\kern0pt}{\isacharbrackright}{\kern0pt}\ {\isacharparenleft}{\kern0pt}\isaconst{gmkC}\ {\isacharparenleft}{\kern0pt}\isaconst{gms{\isacharunderscore}{\kern0pt}erO}\ \isavar{c}{\isacharparenright}{\kern0pt}\ {\isacharbrackleft}{\kern0pt}{\isacharbrackright}{\kern0pt}{\isacharparenright}{\kern0pt}\ {\isacharparenleft}{\kern0pt}\isaconst{gmkC}\ {\isacharparenleft}{\kern0pt}\isaconst{gms{\isacharunderscore}{\kern0pt}erO}\ \isavar{c}{\isacharparenright}{\kern0pt}\ {\isacharbrackleft}{\kern0pt}{\isacharbrackright}{\kern0pt}{\isacharparenright}{\kern0pt}{\isacharparenright}{\kern0pt}}%
}%
\SNIP{Hybrids-Paper-Statements:thm:grk-closed-El0-0}{%
\isakeywordONE{thm}\isamarkupfalse%
\ grk{\isacharunderscore}{\kern0pt}closed{\isacharunderscore}{\kern0pt}El{\isadigit{0}}%
\isanewline%
}%
\SNIP{Hybrids-Paper-Statements:thm:grk-closed-El0-1}{%
\isa{\isaconst{gml{\isacharunderscore}{\kern0pt}der}\ {\isacharparenleft}{\kern0pt}\isaconst{JEl}\ {\isacharbrackleft}{\kern0pt}{\isacharbrackright}{\kern0pt}\ \isavar{c}\ \isavar{A}{\isacharparenright}{\kern0pt}\ {\isasymLongrightarrow}\ \isaconst{grk{\isacharunderscore}{\kern0pt}ent}\ \isavar{{\isasymTheta}}\ {\isacharparenleft}{\kern0pt}\isaconst{rim{\isacharunderscore}{\kern0pt}per}\ \isaconst{grk{\isacharunderscore}{\kern0pt}imp}\ {\isacharparenleft}{\kern0pt}\isaconst{gms{\isacharunderscore}{\kern0pt}erT}\ \isavar{A}{\isacharparenright}{\kern0pt}\ \isaconst{gmsV}\ {\isacharbrackleft}{\kern0pt}{\isacharbrackright}{\kern0pt}\ {\isacharparenleft}{\kern0pt}\isaconst{gmkC}\ {\isacharparenleft}{\kern0pt}\isaconst{gms{\isacharunderscore}{\kern0pt}erO}\ \isavar{c}{\isacharparenright}{\kern0pt}\ {\isacharbrackleft}{\kern0pt}{\isacharbrackright}{\kern0pt}{\isacharparenright}{\kern0pt}\ {\isacharparenleft}{\kern0pt}\isaconst{gmkC}\ {\isacharparenleft}{\kern0pt}\isaconst{gms{\isacharunderscore}{\kern0pt}erO}\ \isavar{c}{\isacharparenright}{\kern0pt}\ {\isacharbrackleft}{\kern0pt}{\isacharbrackright}{\kern0pt}{\isacharparenright}{\kern0pt}{\isacharparenright}{\kern0pt}}%
}%
\SNIP{Hybrids-Paper-Statements:thm:grk-cmVal-rga-0}{%
\isakeywordONE{thm}\isamarkupfalse%
\ grk{\isacharunderscore}{\kern0pt}cmVal{\isacharunderscore}{\kern0pt}rga%
\isanewline%
}%
\SNIP{Hybrids-Paper-Statements:thm:grk-cmVal-rga-1}{%
\isa{{\isasymlbrakk}{\isasymemptyset}\ {\isasymturnstile}\ \isavar{c}\ \isactrlbold N{\isacharsemicolon}{\kern0pt}\ \isaconst{grk{\isacharunderscore}{\kern0pt}ent}\ {\isasymemptyset}\ {\isacharparenleft}{\kern0pt}\isaconst{cmVal}\ \isavar{c}\ {\isacharparenleft}{\kern0pt}\isactrlbold n\isavar{n}{\isacharparenright}{\kern0pt}{\isacharparenright}{\kern0pt}{\isasymrbrakk}\ {\isasymLongrightarrow}\ {\isasymemptyset}\ {\isasymturnstile}\ \isaconst{cmVal}\ \isavar{c}\ {\isacharparenleft}{\kern0pt}\isactrlbold n\isavar{n}{\isacharparenright}{\kern0pt}}%
}%
\SNIP{Hybrids-Paper-Statements:thm:grk-cm-val-fun0-0}{%
\isakeywordONE{thm}\isamarkupfalse%
\ grk{\isacharunderscore}{\kern0pt}cm{\isacharunderscore}{\kern0pt}val{\isacharunderscore}{\kern0pt}fun{\isadigit{0}}%
\isanewline%
}%
\SNIP{Hybrids-Paper-Statements:thm:grk-cm-val-fun0-1}{%
\isa{{\isasymlbrakk}\isaconst{grk{\isacharunderscore}{\kern0pt}ent}\ \isavar{{\isasymTheta}}\ {\isacharparenleft}{\kern0pt}\isaconst{cmVal}\ \isavar{c}\ {\isacharparenleft}{\kern0pt}\isactrlbold n\isavar{a}{\isacharparenright}{\kern0pt}{\isacharparenright}{\kern0pt}{\isacharsemicolon}{\kern0pt}\ \isaconst{grk{\isacharunderscore}{\kern0pt}ent}\ \isavar{{\isasymTheta}}\ {\isacharparenleft}{\kern0pt}\isaconst{cmVal}\ \isavar{c}\ {\isacharparenleft}{\kern0pt}\isactrlbold n\isavar{b}{\isacharparenright}{\kern0pt}{\isacharparenright}{\kern0pt}{\isacharsemicolon}{\kern0pt}\ \isaconst{grk{\isacharunderscore}{\kern0pt}ent}\ \isavar{{\isasymTheta}}\ {\isacharparenleft}{\kern0pt}\isavar{c}\ \isactrlbold N{\isacharparenright}{\kern0pt}{\isasymrbrakk}\ {\isasymLongrightarrow}\ \isaconst{grk{\isacharunderscore}{\kern0pt}ent}\ \isavar{{\isasymTheta}}\ {\isacharparenleft}{\kern0pt}\isactrlbold n\isavar{a}\ \isactrlbold {\isacharequal}{\kern0pt}\ \isactrlbold n\isavar{b}{\isacharparenright}{\kern0pt}}%
}%
\SNIP{Hybrids-Paper-Statements:thm:grk-codeval-N-eq-0}{%
\isakeywordONE{thm}\isamarkupfalse%
\ grk{\isacharunderscore}{\kern0pt}codeval{\isacharunderscore}{\kern0pt}N{\isacharunderscore}{\kern0pt}eq%
\isanewline%
}%
\SNIP{Hybrids-Paper-Statements:thm:grk-codeval-N-eq-1}{%
\isa{\isaconst{gml{\isacharunderscore}{\kern0pt}der}\ {\isacharparenleft}{\kern0pt}\isaconst{JElEq}\ {\isacharbrackleft}{\kern0pt}{\isacharbrackright}{\kern0pt}\ \isavar{a}\ \isavar{b}\ \isaconst{gmlNat}{\isacharparenright}{\kern0pt}\ {\isasymLongrightarrow}\ {\isasymexists}\isabound{n}{\isachardot}{\kern0pt}\ \isaconst{grk{\isacharunderscore}{\kern0pt}ent}\ {\isasymemptyset}\ {\isacharparenleft}{\kern0pt}\isaconst{cmVal}\ {\isacharparenleft}{\kern0pt}\isaconst{gmkC}\ {\isacharparenleft}{\kern0pt}\isaconst{gms{\isacharunderscore}{\kern0pt}erO}\ \isavar{a}{\isacharparenright}{\kern0pt}\ {\isacharbrackleft}{\kern0pt}{\isacharbrackright}{\kern0pt}{\isacharparenright}{\kern0pt}\ {\isacharparenleft}{\kern0pt}\isactrlbold n\isabound{n}{\isacharparenright}{\kern0pt}{\isacharparenright}{\kern0pt}\ {\isasymand}\ \isaconst{grk{\isacharunderscore}{\kern0pt}ent}\ {\isasymemptyset}\ {\isacharparenleft}{\kern0pt}\isaconst{cmVal}\ {\isacharparenleft}{\kern0pt}\isaconst{gmkC}\ {\isacharparenleft}{\kern0pt}\isaconst{gms{\isacharunderscore}{\kern0pt}erO}\ \isavar{b}{\isacharparenright}{\kern0pt}\ {\isacharbrackleft}{\kern0pt}{\isacharbrackright}{\kern0pt}{\isacharparenright}{\kern0pt}\ {\isacharparenleft}{\kern0pt}\isactrlbold n\isabound{n}{\isacharparenright}{\kern0pt}{\isacharparenright}{\kern0pt}}%
}%
\SNIP{Hybrids-Paper-Statements:thm:grk-codeval-N-eq-rga-0}{%
\isakeywordONE{thm}\isamarkupfalse%
\ grk{\isacharunderscore}{\kern0pt}codeval{\isacharunderscore}{\kern0pt}N{\isacharunderscore}{\kern0pt}eq{\isacharunderscore}{\kern0pt}rga%
\isanewline%
}%
\SNIP{Hybrids-Paper-Statements:thm:grk-codeval-N-eq-rga-1}{%
\isa{\isaconst{gml{\isacharunderscore}{\kern0pt}der}\ {\isacharparenleft}{\kern0pt}\isaconst{JElEq}\ {\isacharbrackleft}{\kern0pt}{\isacharbrackright}{\kern0pt}\ \isavar{a}\ \isavar{b}\ \isaconst{gmlNat}{\isacharparenright}{\kern0pt}\ {\isasymLongrightarrow}\ {\isasymexists}\isabound{n}{\isachardot}{\kern0pt}\ {\isasymemptyset}\ {\isasymturnstile}\ \isaconst{cmVal}\ {\isacharparenleft}{\kern0pt}\isaconst{gmkC}\ {\isacharparenleft}{\kern0pt}\isaconst{gms{\isacharunderscore}{\kern0pt}erO}\ \isavar{a}{\isacharparenright}{\kern0pt}\ {\isacharbrackleft}{\kern0pt}{\isacharbrackright}{\kern0pt}{\isacharparenright}{\kern0pt}\ {\isacharparenleft}{\kern0pt}\isactrlbold n\isabound{n}{\isacharparenright}{\kern0pt}\ {\isasymand}\ {\isasymemptyset}\ {\isasymturnstile}\ \isaconst{cmVal}\ {\isacharparenleft}{\kern0pt}\isaconst{gmkC}\ {\isacharparenleft}{\kern0pt}\isaconst{gms{\isacharunderscore}{\kern0pt}erO}\ \isavar{b}{\isacharparenright}{\kern0pt}\ {\isacharbrackleft}{\kern0pt}{\isacharbrackright}{\kern0pt}{\isacharparenright}{\kern0pt}\ {\isacharparenleft}{\kern0pt}\isactrlbold n\isabound{n}{\isacharparenright}{\kern0pt}}%
}%
\SNIP{Hybrids-Paper-Statements:thm:grk-curryN-eq-0}{%
\isakeywordONE{thm}\isamarkupfalse%
\ grk{\isacharunderscore}{\kern0pt}curryN{\isacharunderscore}{\kern0pt}eq%
\isanewline%
}%
\SNIP{Hybrids-Paper-Statements:thm:grk-curryN-eq-1}{%
\isa{\isaconst{grk{\isacharunderscore}{\kern0pt}curryN}\ \isavar{D}\ \isavar{n}\ {\isacharequal}{\kern0pt}\ \isaconst{sri{\isacharunderscore}{\kern0pt}host{\isachardot}{\kern0pt}grk{\isacharunderscore}{\kern0pt}cfix}\ \isaconst{grk{\isacharunderscore}{\kern0pt}ar}\ {\isacharparenleft}{\kern0pt}\isaconst{grk{\isacharunderscore}{\kern0pt}enc}\ {\isacharparenleft}{\kern0pt}\isavar{D}{\isacharcomma}{\kern0pt}\ \isavar{n}{\isacharparenright}{\kern0pt}{\isacharparenright}{\kern0pt}}%
}%
\SNIP{Hybrids-Paper-Statements:thm:grk-curry-N0-0}{%
\isakeywordONE{thm}\isamarkupfalse%
\ grk{\isacharunderscore}{\kern0pt}curry{\isacharunderscore}{\kern0pt}N{\isadigit{0}}%
\isanewline%
}%
\SNIP{Hybrids-Paper-Statements:thm:grk-curry-N0-1}{%
\isa{\isaconst{grk{\isacharunderscore}{\kern0pt}curry}\ \isavar{D}\ {\isacharequal}{\kern0pt}\ \isaconst{grk{\isacharunderscore}{\kern0pt}curryN}\ \isavar{D}\ {\isadigit{0}}}%
}%
\SNIP{Hybrids-Paper-Statements:thm:grk-curry-elim-0}{%
\isakeywordONE{thm}\isamarkupfalse%
\ grk{\isacharunderscore}{\kern0pt}curry{\isacharunderscore}{\kern0pt}elim%
\isanewline%
}%
\SNIP{Hybrids-Paper-Statements:thm:grk-curry-elim-1}{%
\isa{\isaconst{grk{\isacharunderscore}{\kern0pt}ent}\ {\isacharparenleft}{\kern0pt}\isaconst{rim{\isacharunderscore}{\kern0pt}hyp}\ \isaconst{grk{\isacharunderscore}{\kern0pt}imp}\ \isavar{D}\ \isaconst{gmsV}\ {\isacharbrackleft}{\kern0pt}{\isacharbrackright}{\kern0pt}\ {\isacharparenleft}{\kern0pt}\isaconst{grk{\isacharunderscore}{\kern0pt}curry}\ \isavar{D}{\isacharparenright}{\kern0pt}\ {\isacharparenleft}{\kern0pt}\isaconst{grk{\isacharunderscore}{\kern0pt}curry}\ \isavar{D}{\isacharparenright}{\kern0pt}\ {\isacharparenleft}{\kern0pt}\isaconst{grk{\isacharunderscore}{\kern0pt}curry}\ \isavar{D}{\isacharparenright}{\kern0pt}\ {\isasymtriangleright}\ \isaconst{grk{\isacharunderscore}{\kern0pt}curry}\ \isavar{D}\ {\isasymtriangleright}\ \isavar{{\isasymGamma}}{\isacharparenright}{\kern0pt}\ {\isacharparenleft}{\kern0pt}\isactrlbold {\isadigit{0}}\ \isactrlbold {\isacharequal}{\kern0pt}\ \isactrlbold n{\isadigit{1}}{\isacharparenright}{\kern0pt}}%
}%
\SNIP{Hybrids-Paper-Statements:thm:grk-curry-independent-0}{%
\isakeywordONE{thm}\isamarkupfalse%
\ grk{\isacharunderscore}{\kern0pt}curry{\isacharunderscore}{\kern0pt}independent%
\isanewline%
}%
\SNIP{Hybrids-Paper-Statements:thm:grk-curry-independent-1}{%
\isa{{\isasymnot}\ \isaconst{grk{\isacharunderscore}{\kern0pt}ent}\ {\isasymemptyset}\ {\isacharparenleft}{\kern0pt}\isaconst{grk{\isacharunderscore}{\kern0pt}curry}\ \isavar{D}{\isacharparenright}{\kern0pt}\isasep\isanewline%
}%
\SNIP{Hybrids-Paper-Statements:thm:grk-curry-independent-2}{%
{\isasymnot}\ \isaconst{grk{\isacharunderscore}{\kern0pt}ent}\ {\isasymemptyset}\ {\isacharparenleft}{\kern0pt}\isactrlbold {\isasymnot}\isaconst{grk{\isacharunderscore}{\kern0pt}curry}\ \isavar{D}{\isacharparenright}{\kern0pt}}%
}%
\SNIP{Hybrids-Paper-Statements:thm:grk-dperN-val-0}{%
\isakeywordONE{thm}\isamarkupfalse%
\ grk{\isacharunderscore}{\kern0pt}dperN{\isacharunderscore}{\kern0pt}val%
\isanewline%
}%
\SNIP{Hybrids-Paper-Statements:thm:grk-dperN-val-1}{%
\isa{\isaconst{grk{\isacharunderscore}{\kern0pt}ent}\ {\isasymemptyset}\ {\isacharparenleft}{\kern0pt}\isaconst{dper}\ \isaconst{DN}\ \isavar{c}\ \isavar{d}{\isacharparenright}{\kern0pt}\ {\isasymLongrightarrow}\ {\isasymexists}\isabound{n}{\isachardot}{\kern0pt}\ \isaconst{grk{\isacharunderscore}{\kern0pt}ent}\ {\isasymemptyset}\ {\isacharparenleft}{\kern0pt}\isaconst{cmVal}\ \isavar{c}\ {\isacharparenleft}{\kern0pt}\isactrlbold n\isabound{n}{\isacharparenright}{\kern0pt}{\isacharparenright}{\kern0pt}\ {\isasymand}\ \isaconst{grk{\isacharunderscore}{\kern0pt}ent}\ {\isasymemptyset}\ {\isacharparenleft}{\kern0pt}\isaconst{cmVal}\ \isavar{d}\ {\isacharparenleft}{\kern0pt}\isactrlbold n\isabound{n}{\isacharparenright}{\kern0pt}{\isacharparenright}{\kern0pt}}%
}%
\SNIP{Hybrids-Paper-Statements:thm:grk-embed-0}{%
\isakeywordONE{thm}\isamarkupfalse%
\ grk{\isacharunderscore}{\kern0pt}embed%
\isanewline%
}%
\SNIP{Hybrids-Paper-Statements:thm:grk-embed-1}{%
\isa{\isavar{{\isasymGamma}}\ {\isasymturnstile}\ \isavar{c}\ {\isasymLongrightarrow}\ \isaconst{grk{\isacharunderscore}{\kern0pt}ent}\ \isavar{{\isasymGamma}}\ \isavar{c}}%
}%
\SNIP{Hybrids-Paper-Statements:thm:grk-ex-PiPi-unfold-0}{%
\isakeywordONE{thm}\isamarkupfalse%
\ grk{\isacharunderscore}{\kern0pt}ex{\isacharunderscore}{\kern0pt}PiPi{\isacharunderscore}{\kern0pt}unfold%
\isanewline%
}%
\SNIP{Hybrids-Paper-Statements:thm:grk-ex-PiPi-unfold-1}{%
\isa{\isaconst{rim{\isacharunderscore}{\kern0pt}per}\ \isaconst{grk{\isacharunderscore}{\kern0pt}imp}\ {\isacharparenleft}{\kern0pt}\isaconst{gmsPi}\ {\isacharparenleft}{\kern0pt}\isaconst{gmsPi}\ \isaconst{gmsNat}\ \isaconst{gmsNat}{\isacharparenright}{\kern0pt}\ \isaconst{gmsNat}{\isacharparenright}{\kern0pt}\ \isaconst{gmsV}\ {\isacharbrackleft}{\kern0pt}{\isacharbrackright}{\kern0pt}\ \isavar{z}\ \isavar{z{\isacharprime}{\kern0pt}}\ {\isacharequal}{\kern0pt}\ \isaconst{allq}\ {\isacharparenleft}{\kern0pt}\isaconst{allq}\ {\isacharparenleft}{\kern0pt}\isaconst{allq}\ {\isacharparenleft}{\kern0pt}\isaconst{sri{\isacharunderscore}{\kern0pt}tab{\isachardot}{\kern0pt}sri{\isacharunderscore}{\kern0pt}F}\ {\isacharparenleft}{\kern0pt}\isaconst{grk{\isacharunderscore}{\kern0pt}enc}\ {\isacharparenleft}{\kern0pt}\isaconst{gmsPi}\ \isaconst{gmsNat}\ \isaconst{gmsNat}{\isacharcomma}{\kern0pt}\ {\isadigit{0}}{\isacharparenright}{\kern0pt}{\isacharparenright}{\kern0pt}\ {\isacharbrackleft}{\kern0pt}\isaconst{trmVar}\ {\isadigit{2}}{\isacharcomma}{\kern0pt}\ \isaconst{trmVar}\ {\isadigit{1}}{\isacharcomma}{\kern0pt}\ \isactrlbold v\isactrlsub {\isadigit{0}}{\isacharbrackright}{\kern0pt}\ {\isacharparenleft}{\kern0pt}\isaconst{dper}\ \isaconst{DN}\ {\isacharparenleft}{\kern0pt}\isaconst{cmApp}\ {\isacharparenleft}{\kern0pt}\isaconst{lift}\ {\isadigit{0}}\ {\isadigit{3}}\ \isavar{z}{\isacharparenright}{\kern0pt}\ {\isacharparenleft}{\kern0pt}\isaconst{trmVar}\ {\isadigit{2}}{\isacharparenright}{\kern0pt}{\isacharparenright}{\kern0pt}\ {\isacharparenleft}{\kern0pt}\isaconst{cmApp}\ {\isacharparenleft}{\kern0pt}\isaconst{lift}\ {\isadigit{0}}\ {\isadigit{3}}\ \isavar{z{\isacharprime}{\kern0pt}}{\isacharparenright}{\kern0pt}\ {\isacharparenleft}{\kern0pt}\isaconst{trmVar}\ {\isadigit{1}}{\isacharparenright}{\kern0pt}{\isacharparenright}{\kern0pt}{\isacharparenright}{\kern0pt}{\isacharparenright}{\kern0pt}{\isacharparenright}{\kern0pt}{\isacharparenright}{\kern0pt}}%
}%
\SNIP{Hybrids-Paper-Statements:thm:grk-ex-ante-0}{%
\isakeywordONE{thm}\isamarkupfalse%
\ grk{\isacharunderscore}{\kern0pt}ex{\isacharunderscore}{\kern0pt}ante%
\isanewline%
}%
\SNIP{Hybrids-Paper-Statements:thm:grk-ex-ante-1}{%
\isa{\isaconst{grk{\isacharunderscore}{\kern0pt}ante}\ {\isacharparenleft}{\kern0pt}\isaconst{grk{\isacharunderscore}{\kern0pt}enc}\ {\isacharparenleft}{\kern0pt}\isaconst{gmsPi}\ \isaconst{gmsNat}\ \isaconst{gmsNat}{\isacharcomma}{\kern0pt}\ {\isadigit{0}}{\isacharparenright}{\kern0pt}{\isacharparenright}{\kern0pt}\ {\isacharbrackleft}{\kern0pt}\isavar{x}{\isacharcomma}{\kern0pt}\ \isavar{x{\isacharprime}{\kern0pt}}{\isacharcomma}{\kern0pt}\ \isavar{w}{\isacharbrackright}{\kern0pt}\ {\isacharequal}{\kern0pt}\ \isaconst{rim{\isacharunderscore}{\kern0pt}per}\ \isaconst{grk{\isacharunderscore}{\kern0pt}imp}\ {\isacharparenleft}{\kern0pt}\isaconst{gmsPi}\ \isaconst{gmsNat}\ \isaconst{gmsNat}{\isacharparenright}{\kern0pt}\ \isaconst{gmsV}\ {\isacharbrackleft}{\kern0pt}{\isacharbrackright}{\kern0pt}\ \isavar{x}\ \isavar{x{\isacharprime}{\kern0pt}}}%
}%
\SNIP{Hybrids-Paper-Statements:thm:grk-ex-app-read-0}{%
\isakeywordONE{thm}\isamarkupfalse%
\ grk{\isacharunderscore}{\kern0pt}ex{\isacharunderscore}{\kern0pt}app{\isacharunderscore}{\kern0pt}read%
\isanewline%
}%
\SNIP{Hybrids-Paper-Statements:thm:grk-ex-app-read-1}{%
\isa{\isaconst{grk{\isacharunderscore}{\kern0pt}ent}\ {\isasymemptyset}\ {\isacharparenleft}{\kern0pt}\isaconst{dper}\ \isaconst{DN}\ {\isacharparenleft}{\kern0pt}\isaconst{cmApp}\ {\isacharparenleft}{\kern0pt}\isaconst{gmkC}\ {\isacharparenleft}{\kern0pt}\isaconst{gms{\isacharunderscore}{\kern0pt}erO}\ \isaconst{grk{\isacharunderscore}{\kern0pt}ex{\isacharunderscore}{\kern0pt}A{\isadigit{0}}}{\isacharparenright}{\kern0pt}\ {\isacharbrackleft}{\kern0pt}{\isacharbrackright}{\kern0pt}{\isacharparenright}{\kern0pt}\ {\isacharparenleft}{\kern0pt}\isaconst{gmkC}\ {\isacharparenleft}{\kern0pt}\isaconst{gms{\isacharunderscore}{\kern0pt}erO}\ \isaconst{grk{\isacharunderscore}{\kern0pt}ex{\isacharunderscore}{\kern0pt}id}{\isacharparenright}{\kern0pt}\ {\isacharbrackleft}{\kern0pt}{\isacharbrackright}{\kern0pt}{\isacharparenright}{\kern0pt}{\isacharparenright}{\kern0pt}\ {\isacharparenleft}{\kern0pt}\isaconst{cmApp}\ {\isacharparenleft}{\kern0pt}\isaconst{gmkC}\ {\isacharparenleft}{\kern0pt}\isaconst{gms{\isacharunderscore}{\kern0pt}erO}\ \isaconst{grk{\isacharunderscore}{\kern0pt}ex{\isacharunderscore}{\kern0pt}A{\isadigit{0}}}{\isacharparenright}{\kern0pt}\ {\isacharbrackleft}{\kern0pt}{\isacharbrackright}{\kern0pt}{\isacharparenright}{\kern0pt}\ {\isacharparenleft}{\kern0pt}\isaconst{gmkC}\ {\isacharparenleft}{\kern0pt}\isaconst{gms{\isacharunderscore}{\kern0pt}erO}\ \isaconst{grk{\isacharunderscore}{\kern0pt}ex{\isacharunderscore}{\kern0pt}id}{\isacharparenright}{\kern0pt}\ {\isacharbrackleft}{\kern0pt}{\isacharbrackright}{\kern0pt}{\isacharparenright}{\kern0pt}{\isacharparenright}{\kern0pt}{\isacharparenright}{\kern0pt}}%
}%
\SNIP{Hybrids-Paper-Statements:thm:grk-ex-app-val-0}{%
\isakeywordONE{thm}\isamarkupfalse%
\ grk{\isacharunderscore}{\kern0pt}ex{\isacharunderscore}{\kern0pt}app{\isacharunderscore}{\kern0pt}val%
\isanewline%
}%
\SNIP{Hybrids-Paper-Statements:thm:grk-ex-app-val-1}{%
\isa{{\isasymemptyset}\ {\isasymturnstile}\ \isaconst{cmVal}\ {\isacharparenleft}{\kern0pt}\isaconst{gmkC}\ {\isacharparenleft}{\kern0pt}\isaconst{gms{\isacharunderscore}{\kern0pt}erO}\ {\isacharparenleft}{\kern0pt}\isaconst{gmlApp}\ \isaconst{grk{\isacharunderscore}{\kern0pt}ex{\isacharunderscore}{\kern0pt}A{\isadigit{0}}}\ \isaconst{grk{\isacharunderscore}{\kern0pt}ex{\isacharunderscore}{\kern0pt}id}{\isacharparenright}{\kern0pt}{\isacharparenright}{\kern0pt}\ {\isacharbrackleft}{\kern0pt}{\isacharbrackright}{\kern0pt}{\isacharparenright}{\kern0pt}\ \isactrlbold {\isadigit{0}}}%
}%
\SNIP{Hybrids-Paper-Statements:thm:grk-ex-levels-0}{%
\isakeywordONE{thm}\isamarkupfalse%
\ grk{\isacharunderscore}{\kern0pt}ex{\isacharunderscore}{\kern0pt}levels%
\isanewline%
}%
\SNIP{Hybrids-Paper-Statements:thm:grk-ex-levels-1}{%
\isa{\isaconst{grk{\isacharunderscore}{\kern0pt}lv}\ {\isacharparenleft}{\kern0pt}\isaconst{grk{\isacharunderscore}{\kern0pt}enc}\ {\isacharparenleft}{\kern0pt}\isaconst{gmsPi}\ \isaconst{gmsNat}\ \isaconst{gmsNat}{\isacharcomma}{\kern0pt}\ {\isadigit{0}}{\isacharparenright}{\kern0pt}{\isacharparenright}{\kern0pt}\ {\isacharequal}{\kern0pt}\ {\isadigit{3}}\isasep\isanewline%
}%
\SNIP{Hybrids-Paper-Statements:thm:grk-ex-levels-2}{%
\isaconst{grk{\isacharunderscore}{\kern0pt}lv}\ {\isacharparenleft}{\kern0pt}\isaconst{grk{\isacharunderscore}{\kern0pt}enc}\ {\isacharparenleft}{\kern0pt}\isaconst{gmsNat}{\isacharcomma}{\kern0pt}\ {\isadigit{0}}{\isacharparenright}{\kern0pt}{\isacharparenright}{\kern0pt}\ {\isacharequal}{\kern0pt}\ {\isadigit{1}}}%
}%
\SNIP{Hybrids-Paper-Statements:thm:grk-fin0-E0-0}{%
\isakeywordONE{thm}\isamarkupfalse%
\ grk{\isacharunderscore}{\kern0pt}fin{\isadigit{0}}{\isacharunderscore}{\kern0pt}E{\isadigit{0}}%
\isanewline%
}%
\SNIP{Hybrids-Paper-Statements:thm:grk-fin0-E0-1}{%
\isa{{\isasymlbrakk}\isaconst{grk{\isacharunderscore}{\kern0pt}ent}\ \isavar{{\isasymTheta}}\ {\isacharparenleft}{\kern0pt}\isaconst{rim{\isacharunderscore}{\kern0pt}per}\ \isaconst{grk{\isacharunderscore}{\kern0pt}imp}\ {\isacharparenleft}{\kern0pt}\isaconst{gmsFin}\ {\isadigit{0}}{\isacharparenright}{\kern0pt}\ \isavar{{\isasymtau}}\ \isavar{{\isasymrho}}\ \isavar{z}\ \isavar{z{\isacharprime}{\kern0pt}}{\isacharparenright}{\kern0pt}{\isacharsemicolon}{\kern0pt}\ \isaconst{grk{\isacharunderscore}{\kern0pt}ent}\ \isavar{{\isasymTheta}}\ {\isacharparenleft}{\kern0pt}\isavar{z}\ \isactrlbold N{\isacharparenright}{\kern0pt}{\isacharsemicolon}{\kern0pt}\ \isaconst{grk{\isacharunderscore}{\kern0pt}ent}\ \isavar{{\isasymTheta}}\ {\isacharparenleft}{\kern0pt}\isavar{z{\isacharprime}{\kern0pt}}\ \isactrlbold N{\isacharparenright}{\kern0pt}{\isacharsemicolon}{\kern0pt}\ \isaconst{wftx}\ \isaconst{grk{\isacharunderscore}{\kern0pt}E}\ \isavar{c}{\isasymrbrakk}\ {\isasymLongrightarrow}\ \isaconst{grk{\isacharunderscore}{\kern0pt}ent}\ \isavar{{\isasymTheta}}\ \isavar{c}}%
}%
\SNIP{Hybrids-Paper-Statements:thm:grk-imp-E-0}{%
\isakeywordONE{thm}\isamarkupfalse%
\ grk{\isacharunderscore}{\kern0pt}imp{\isacharunderscore}{\kern0pt}E%
\isanewline%
}%
\SNIP{Hybrids-Paper-Statements:thm:grk-imp-E-1}{%
\isa{{\isasymlbrakk}\isaconst{grk{\isacharunderscore}{\kern0pt}ent}\ \isavar{{\isasymGamma}}\ {\isacharparenleft}{\kern0pt}\isaconst{grk{\isacharunderscore}{\kern0pt}imp}\ \isavar{D}\ \isavar{x}\ \isavar{x{\isacharprime}{\kern0pt}}\ \isavar{w}\ \isavar{es}\ \isavar{b}{\isacharparenright}{\kern0pt}{\isacharsemicolon}{\kern0pt}\ \isaconst{grk{\isacharunderscore}{\kern0pt}ent}\ \isavar{{\isasymGamma}}\ {\isacharparenleft}{\kern0pt}\isaconst{rim{\isacharunderscore}{\kern0pt}hyp}\ \isaconst{grk{\isacharunderscore}{\kern0pt}imp}\ \isavar{D}\ \isaconst{gmsV}\ \isavar{es}\ \isavar{x}\ \isavar{x{\isacharprime}{\kern0pt}}\ \isavar{w}{\isacharparenright}{\kern0pt}{\isasymrbrakk}\ {\isasymLongrightarrow}\ \isaconst{grk{\isacharunderscore}{\kern0pt}ent}\ \isavar{{\isasymGamma}}\ \isavar{b}}%
}%
\SNIP{Hybrids-Paper-Statements:thm:grk-imp-F-0}{%
\isakeywordONE{thm}\isamarkupfalse%
\ grk{\isacharunderscore}{\kern0pt}imp{\isacharunderscore}{\kern0pt}F%
\isanewline%
}%
\SNIP{Hybrids-Paper-Statements:thm:grk-imp-F-1}{%
\isa{\isaconst{grk{\isacharunderscore}{\kern0pt}imp}\ \isavar{D}\ \isavar{x}\ \isavar{x{\isacharprime}{\kern0pt}}\ \isavar{w}\ \isavar{es}\ \isavar{b}\ {\isacharequal}{\kern0pt}\ \isaconst{sri{\isacharunderscore}{\kern0pt}tab{\isachardot}{\kern0pt}sri{\isacharunderscore}{\kern0pt}F}\ {\isacharparenleft}{\kern0pt}\isaconst{grk{\isacharunderscore}{\kern0pt}enc}\ {\isacharparenleft}{\kern0pt}\isavar{D}{\isacharcomma}{\kern0pt}\ \isaconst{length}\ \isavar{es}{\isacharparenright}{\kern0pt}{\isacharparenright}{\kern0pt}\ {\isacharparenleft}{\kern0pt}\isavar{x}\ {\isacharhash}{\kern0pt}\ \isavar{x{\isacharprime}{\kern0pt}}\ {\isacharhash}{\kern0pt}\ \isavar{w}\ {\isacharhash}{\kern0pt}\ \isavar{es}{\isacharparenright}{\kern0pt}\ \isavar{b}}%
}%
\SNIP{Hybrids-Paper-Statements:thm:grk-imp-I-0}{%
\isakeywordONE{thm}\isamarkupfalse%
\ grk{\isacharunderscore}{\kern0pt}imp{\isacharunderscore}{\kern0pt}I%
\isanewline%
}%
\SNIP{Hybrids-Paper-Statements:thm:grk-imp-I-1}{%
\isa{{\isasymlbrakk}\isaconst{grk{\isacharunderscore}{\kern0pt}ent}\ \isavar{{\isasymGamma}}\ {\isacharparenleft}{\kern0pt}\isavar{x}\ \isactrlbold N{\isacharparenright}{\kern0pt}{\isacharsemicolon}{\kern0pt}\ \isaconst{grk{\isacharunderscore}{\kern0pt}ent}\ \isavar{{\isasymGamma}}\ {\isacharparenleft}{\kern0pt}\isavar{x{\isacharprime}{\kern0pt}}\ \isactrlbold N{\isacharparenright}{\kern0pt}{\isacharsemicolon}{\kern0pt}\ \isaconst{grk{\isacharunderscore}{\kern0pt}ent}\ \isavar{{\isasymGamma}}\ {\isacharparenleft}{\kern0pt}\isavar{w}\ \isactrlbold N{\isacharparenright}{\kern0pt}{\isacharsemicolon}{\kern0pt}\ {\isasymforall}\isabound{e}{\isasymin}\isaconst{set}\ \isavar{es}{\isachardot}{\kern0pt}\ \isaconst{grk{\isacharunderscore}{\kern0pt}ent}\ \isavar{{\isasymGamma}}\ {\isacharparenleft}{\kern0pt}\isabound{e}\ \isactrlbold N{\isacharparenright}{\kern0pt}{\isacharsemicolon}{\kern0pt}\ \isaconst{grk{\isacharunderscore}{\kern0pt}ent}\ {\isacharparenleft}{\kern0pt}\isaconst{rim{\isacharunderscore}{\kern0pt}hyp}\ \isaconst{grk{\isacharunderscore}{\kern0pt}imp}\ \isavar{D}\ \isaconst{gmsV}\ \isavar{es}\ \isavar{x}\ \isavar{x{\isacharprime}{\kern0pt}}\ \isavar{w}\ {\isasymtriangleright}\ \isavar{{\isasymGamma}}{\isacharparenright}{\kern0pt}\ \isavar{b}{\isasymrbrakk}\ {\isasymLongrightarrow}\ \isaconst{grk{\isacharunderscore}{\kern0pt}ent}\ \isavar{{\isasymGamma}}\ {\isacharparenleft}{\kern0pt}\isaconst{grk{\isacharunderscore}{\kern0pt}imp}\ \isavar{D}\ \isavar{x}\ \isavar{x{\isacharprime}{\kern0pt}}\ \isavar{w}\ \isavar{es}\ \isavar{b}{\isacharparenright}{\kern0pt}}%
}%
\SNIP{Hybrids-Paper-Statements:thm:grk-imp-S-0}{%
\isakeywordONE{thm}\isamarkupfalse%
\ grk{\isacharunderscore}{\kern0pt}imp{\isacharunderscore}{\kern0pt}S%
\isanewline%
}%
\SNIP{Hybrids-Paper-Statements:thm:grk-imp-S-1}{%
\isa{\isaconst{rim{\isacharunderscore}{\kern0pt}impS}\ \isaconst{grk{\isacharunderscore}{\kern0pt}imp}}%
}%
\SNIP{Hybrids-Paper-Statements:thm:grk-imp-W-0}{%
\isakeywordONE{thm}\isamarkupfalse%
\ grk{\isacharunderscore}{\kern0pt}imp{\isacharunderscore}{\kern0pt}W%
\isanewline%
}%
\SNIP{Hybrids-Paper-Statements:thm:grk-imp-W-1}{%
\isa{{\isasymlbrakk}\isaconst{wftx}\ \isaconst{grk{\isacharunderscore}{\kern0pt}E}\ \isavar{x}{\isacharsemicolon}{\kern0pt}\ \isaconst{wftx}\ \isaconst{grk{\isacharunderscore}{\kern0pt}E}\ \isavar{x{\isacharprime}{\kern0pt}}{\isacharsemicolon}{\kern0pt}\ \isaconst{wftx}\ \isaconst{grk{\isacharunderscore}{\kern0pt}E}\ \isavar{w}{\isacharsemicolon}{\kern0pt}\ {\isasymforall}\isabound{e}{\isasymin}\isaconst{set}\ \isavar{es}{\isachardot}{\kern0pt}\ \isaconst{wftx}\ \isaconst{grk{\isacharunderscore}{\kern0pt}E}\ \isabound{e}{\isacharsemicolon}{\kern0pt}\ \isaconst{wftx}\ \isaconst{grk{\isacharunderscore}{\kern0pt}E}\ \isavar{b}{\isasymrbrakk}\ {\isasymLongrightarrow}\ \isaconst{wftx}\ \isaconst{grk{\isacharunderscore}{\kern0pt}E}\ {\isacharparenleft}{\kern0pt}\isaconst{grk{\isacharunderscore}{\kern0pt}imp}\ \isavar{D}\ \isavar{x}\ \isavar{x{\isacharprime}{\kern0pt}}\ \isavar{w}\ \isavar{es}\ \isavar{b}{\isacharparenright}{\kern0pt}}%
}%
\SNIP{Hybrids-Paper-Statements:thm:grk-imp-impX-0}{%
\isakeywordONE{thm}\isamarkupfalse%
\ grk{\isacharunderscore}{\kern0pt}imp{\isacharunderscore}{\kern0pt}impX%
\isanewline%
}%
\SNIP{Hybrids-Paper-Statements:thm:grk-imp-impX-1}{%
\isa{\isaconst{grk{\isacharunderscore}{\kern0pt}imp}\ \isavar{D}\ \isavar{x}\ \isavar{x{\isacharprime}{\kern0pt}}\ \isavar{w}\ \isavar{es}\ \isavar{b}\ {\isacharequal}{\kern0pt}\ \isaconst{rim{\isacharunderscore}{\kern0pt}impX}\ {\isacharparenleft}{\kern0pt}{\isasymlambda}\isabound{D{\isacharprime}{\kern0pt}}{\isachardot}{\kern0pt}\ \isaconst{grk{\isacharunderscore}{\kern0pt}enc}\ {\isacharparenleft}{\kern0pt}\isabound{D{\isacharprime}{\kern0pt}}{\isacharcomma}{\kern0pt}\ \isaconst{length}\ \isavar{es}{\isacharparenright}{\kern0pt}{\isacharparenright}{\kern0pt}\ \isavar{D}\ \isavar{x}\ \isavar{x{\isacharprime}{\kern0pt}}\ \isavar{w}\ \isavar{es}\ \isavar{b}}%
}%
\SNIP{Hybrids-Paper-Statements:thm:grk-imp-ok-0}{%
\isakeywordONE{thm}\isamarkupfalse%
\ grk{\isacharunderscore}{\kern0pt}imp{\isacharunderscore}{\kern0pt}ok%
\isanewline%
}%
\SNIP{Hybrids-Paper-Statements:thm:grk-imp-ok-1}{%
\isa{{\isasymlbrakk}\isaconst{rim{\isacharunderscore}{\kern0pt}tsz}\ \isavar{D}\ {\isacharless}{\kern0pt}\ \isavar{L}{\isacharsemicolon}{\kern0pt}\ \isaconst{sri{\isacharunderscore}{\kern0pt}ok}\ \isaconst{grk{\isacharunderscore}{\kern0pt}E}\ {\isacharparenleft}{\kern0pt}{\isasymlambda}\isabound{j}{\isachardot}{\kern0pt}\ \isaconst{grk{\isacharunderscore}{\kern0pt}lv}\ \isabound{j}\ {\isacharless}{\kern0pt}\ \isavar{L}{\isacharparenright}{\kern0pt}\ \isavar{x}{\isacharsemicolon}{\kern0pt}\ \isaconst{sri{\isacharunderscore}{\kern0pt}ok}\ \isaconst{grk{\isacharunderscore}{\kern0pt}E}\ {\isacharparenleft}{\kern0pt}{\isasymlambda}\isabound{j}{\isachardot}{\kern0pt}\ \isaconst{grk{\isacharunderscore}{\kern0pt}lv}\ \isabound{j}\ {\isacharless}{\kern0pt}\ \isavar{L}{\isacharparenright}{\kern0pt}\ \isavar{x{\isacharprime}{\kern0pt}}{\isacharsemicolon}{\kern0pt}\ \isaconst{sri{\isacharunderscore}{\kern0pt}ok}\ \isaconst{grk{\isacharunderscore}{\kern0pt}E}\ {\isacharparenleft}{\kern0pt}{\isasymlambda}\isabound{j}{\isachardot}{\kern0pt}\ \isaconst{grk{\isacharunderscore}{\kern0pt}lv}\ \isabound{j}\ {\isacharless}{\kern0pt}\ \isavar{L}{\isacharparenright}{\kern0pt}\ \isavar{w}{\isacharsemicolon}{\kern0pt}\ {\isasymforall}\isabound{e}{\isasymin}\isaconst{set}\ \isavar{es}{\isachardot}{\kern0pt}\ \isaconst{sri{\isacharunderscore}{\kern0pt}ok}\ \isaconst{grk{\isacharunderscore}{\kern0pt}E}\ {\isacharparenleft}{\kern0pt}{\isasymlambda}\isabound{j}{\isachardot}{\kern0pt}\ \isaconst{grk{\isacharunderscore}{\kern0pt}lv}\ \isabound{j}\ {\isacharless}{\kern0pt}\ \isavar{L}{\isacharparenright}{\kern0pt}\ \isabound{e}{\isacharsemicolon}{\kern0pt}\ \isaconst{sri{\isacharunderscore}{\kern0pt}ok}\ \isaconst{grk{\isacharunderscore}{\kern0pt}E}\ {\isacharparenleft}{\kern0pt}{\isasymlambda}\isabound{j}{\isachardot}{\kern0pt}\ \isaconst{grk{\isacharunderscore}{\kern0pt}lv}\ \isabound{j}\ {\isacharless}{\kern0pt}\ \isavar{L}{\isacharparenright}{\kern0pt}\ \isavar{b}{\isasymrbrakk}\ {\isasymLongrightarrow}\ \isaconst{sri{\isacharunderscore}{\kern0pt}ok}\ \isaconst{grk{\isacharunderscore}{\kern0pt}E}\ {\isacharparenleft}{\kern0pt}{\isasymlambda}\isabound{j}{\isachardot}{\kern0pt}\ \isaconst{grk{\isacharunderscore}{\kern0pt}lv}\ \isabound{j}\ {\isacharless}{\kern0pt}\ \isavar{L}{\isacharparenright}{\kern0pt}\ {\isacharparenleft}{\kern0pt}\isaconst{grk{\isacharunderscore}{\kern0pt}imp}\ \isavar{D}\ \isavar{x}\ \isavar{x{\isacharprime}{\kern0pt}}\ \isavar{w}\ \isavar{es}\ \isavar{b}{\isacharparenright}{\kern0pt}}%
}%
\SNIP{Hybrids-Paper-Statements:thm:grk-pi-E0-0}{%
\isakeywordONE{thm}\isamarkupfalse%
\ grk{\isacharunderscore}{\kern0pt}pi{\isacharunderscore}{\kern0pt}E{\isadigit{0}}%
\isanewline%
}%
\SNIP{Hybrids-Paper-Statements:thm:grk-pi-E0-1}{%
\isa{{\isasymlbrakk}\isaconst{grk{\isacharunderscore}{\kern0pt}ent}\ \isavar{{\isasymTheta}}\ {\isacharparenleft}{\kern0pt}\isaconst{rim{\isacharunderscore}{\kern0pt}per}\ \isaconst{grk{\isacharunderscore}{\kern0pt}imp}\ {\isacharparenleft}{\kern0pt}\isaconst{gmsPi}\ \isavar{A}\ \isavar{B}{\isacharparenright}{\kern0pt}\ \isavar{{\isasymtau}}\ {\isacharbrackleft}{\kern0pt}{\isacharbrackright}{\kern0pt}\ \isavar{z}\ \isavar{z{\isacharprime}{\kern0pt}}{\isacharparenright}{\kern0pt}{\isacharsemicolon}{\kern0pt}\ \isaconst{grk{\isacharunderscore}{\kern0pt}ent}\ \isavar{{\isasymTheta}}\ {\isacharparenleft}{\kern0pt}\isaconst{rim{\isacharunderscore}{\kern0pt}per}\ \isaconst{grk{\isacharunderscore}{\kern0pt}imp}\ \isavar{A}\ \isavar{{\isasymtau}}\ {\isacharbrackleft}{\kern0pt}{\isacharbrackright}{\kern0pt}\ \isavar{x}\ \isavar{x{\isacharprime}{\kern0pt}}{\isacharparenright}{\kern0pt}{\isacharsemicolon}{\kern0pt}\ \isaconst{grk{\isacharunderscore}{\kern0pt}ent}\ \isavar{{\isasymTheta}}\ {\isacharparenleft}{\kern0pt}\isavar{x}\ \isactrlbold N{\isacharparenright}{\kern0pt}{\isacharsemicolon}{\kern0pt}\ \isaconst{grk{\isacharunderscore}{\kern0pt}ent}\ \isavar{{\isasymTheta}}\ {\isacharparenleft}{\kern0pt}\isavar{x{\isacharprime}{\kern0pt}}\ \isactrlbold N{\isacharparenright}{\kern0pt}{\isacharsemicolon}{\kern0pt}\ \isaconst{grk{\isacharunderscore}{\kern0pt}ent}\ \isavar{{\isasymTheta}}\ {\isacharparenleft}{\kern0pt}\isavar{z}\ \isactrlbold N{\isacharparenright}{\kern0pt}{\isacharsemicolon}{\kern0pt}\ \isaconst{grk{\isacharunderscore}{\kern0pt}ent}\ \isavar{{\isasymTheta}}\ {\isacharparenleft}{\kern0pt}\isavar{z{\isacharprime}{\kern0pt}}\ \isactrlbold N{\isacharparenright}{\kern0pt}{\isasymrbrakk}\ {\isasymLongrightarrow}\ \isaconst{grk{\isacharunderscore}{\kern0pt}ent}\ \isavar{{\isasymTheta}}\ {\isacharparenleft}{\kern0pt}\isaconst{rim{\isacharunderscore}{\kern0pt}per}\ \isaconst{grk{\isacharunderscore}{\kern0pt}imp}\ \isavar{B}\ {\isacharparenleft}{\kern0pt}\isaconst{gms{\isacharunderscore}{\kern0pt}upS}\ \isavar{{\isasymtau}}{\isacharparenright}{\kern0pt}\ {\isacharbrackleft}{\kern0pt}\isavar{x}{\isacharbrackright}{\kern0pt}\ {\isacharparenleft}{\kern0pt}\isaconst{cmApp}\ \isavar{z}\ \isavar{x}{\isacharparenright}{\kern0pt}\ {\isacharparenleft}{\kern0pt}\isaconst{cmApp}\ \isavar{z{\isacharprime}{\kern0pt}}\ \isavar{x{\isacharprime}{\kern0pt}}{\isacharparenright}{\kern0pt}{\isacharparenright}{\kern0pt}}%
}%
\SNIP{Hybrids-Paper-Statements:thm:grk-rep-slots-0}{%
\isakeywordONE{thm}\isamarkupfalse%
\ grk{\isacharunderscore}{\kern0pt}rep{\isacharunderscore}{\kern0pt}slots%
\isanewline%
}%
\SNIP{Hybrids-Paper-Statements:thm:grk-rep-slots-1}{%
\isa{\isaconst{replicate}\ {\isacharparenleft}{\kern0pt}\isaconst{grk{\isacharunderscore}{\kern0pt}ar}\ {\isacharparenleft}{\kern0pt}\isaconst{grk{\isacharunderscore}{\kern0pt}enc}\ {\isacharparenleft}{\kern0pt}\isavar{D}{\isacharcomma}{\kern0pt}\ \isavar{n}{\isacharparenright}{\kern0pt}{\isacharparenright}{\kern0pt}{\isacharparenright}{\kern0pt}\ \isavar{y}\ {\isacharequal}{\kern0pt}\ \isavar{y}\ {\isacharhash}{\kern0pt}\ \isavar{y}\ {\isacharhash}{\kern0pt}\ \isavar{y}\ {\isacharhash}{\kern0pt}\ \isaconst{replicate}\ \isavar{n}\ \isavar{y}}%
}%
\SNIP{Hybrids-Paper-Statements:thm:grk-sig-nind-0}{%
\isakeywordONE{thm}\isamarkupfalse%
\ grk{\isacharunderscore}{\kern0pt}sig{\isacharunderscore}{\kern0pt}nind%
\isanewline%
}%
\SNIP{Hybrids-Paper-Statements:thm:grk-sig-nind-1}{%
\isa{\isaconst{gcalc{\isacharunderscore}{\kern0pt}sig{\isacharunderscore}{\kern0pt}nind}\ {\isacharparenleft}{\kern0pt}\isaconst{wftx}\ \isaconst{grk{\isacharunderscore}{\kern0pt}E}{\isacharparenright}{\kern0pt}\ {\isacharparenleft}{\kern0pt}\isaconst{hstepx}\ \isaconst{grk{\isacharunderscore}{\kern0pt}E}{\isacharparenright}{\kern0pt}\ \isaconst{grk{\isacharunderscore}{\kern0pt}ent}}%
}%
\SNIP{Hybrids-Paper-Statements:thm:grk-sig-strip-0}{%
\isakeywordONE{thm}\isamarkupfalse%
\ grk{\isacharunderscore}{\kern0pt}sig{\isacharunderscore}{\kern0pt}strip%
\isanewline%
}%
\SNIP{Hybrids-Paper-Statements:thm:grk-sig-strip-1}{%
\isa{\isaconst{gcalc{\isacharunderscore}{\kern0pt}sig{\isacharunderscore}{\kern0pt}strip}\ {\isacharparenleft}{\kern0pt}\isaconst{wftx}\ \isaconst{grk{\isacharunderscore}{\kern0pt}E}{\isacharparenright}{\kern0pt}\ {\isacharparenleft}{\kern0pt}\isaconst{hstepx}\ \isaconst{grk{\isacharunderscore}{\kern0pt}E}{\isacharparenright}{\kern0pt}\ \isaconst{grk{\isacharunderscore}{\kern0pt}ent}}%
}%
\SNIP{Hybrids-Paper-Statements:thm:grk-tab-obtain-0}{%
\isakeywordONE{thm}\isamarkupfalse%
\ grk{\isacharunderscore}{\kern0pt}tab{\isacharunderscore}{\kern0pt}obtain%
\isanewline%
}%
\SNIP{Hybrids-Paper-Statements:thm:grk-tab-obtain-1}{%
\isa{{\isasymlbrakk}\isavar{k}\ {\isasymin}\ \isaconst{grk{\isacharunderscore}{\kern0pt}E}{\isacharsemicolon}{\kern0pt}\ \isaconst{length}\ \isavar{ts}\ {\isacharequal}{\kern0pt}\ \isaconst{grk{\isacharunderscore}{\kern0pt}ar}\ \isavar{k}{\isacharsemicolon}{\kern0pt}\ {\isasymAnd}\isabound{D}\ \isabound{x}\ \isabound{x{\isacharprime}{\kern0pt}}\ \isabound{w}\ \isabound{es}{\isachardot}{\kern0pt}\ {\isasymlbrakk}\isavar{k}\ {\isacharequal}{\kern0pt}\ \isaconst{grk{\isacharunderscore}{\kern0pt}enc}\ {\isacharparenleft}{\kern0pt}\isabound{D}{\isacharcomma}{\kern0pt}\ \isaconst{length}\ \isabound{es}{\isacharparenright}{\kern0pt}{\isacharsemicolon}{\kern0pt}\ \isavar{ts}\ {\isacharequal}{\kern0pt}\ \isabound{x}\ {\isacharhash}{\kern0pt}\ \isabound{x{\isacharprime}{\kern0pt}}\ {\isacharhash}{\kern0pt}\ \isabound{w}\ {\isacharhash}{\kern0pt}\ \isabound{es}{\isasymrbrakk}\ {\isasymLongrightarrow}\ \isavar{thesis}{\isasymrbrakk}\ {\isasymLongrightarrow}\ \isavar{thesis}}%
}%
\SNIP{Hybrids-Paper-Statements:thm:grk-total-fun-0}{%
\isakeywordONE{thm}\isamarkupfalse%
\ grk{\isacharunderscore}{\kern0pt}total{\isacharunderscore}{\kern0pt}fun%
\isanewline%
}%
\SNIP{Hybrids-Paper-Statements:thm:grk-total-fun-1}{%
\isa{\isaconst{gml{\isacharunderscore}{\kern0pt}der}\ {\isacharparenleft}{\kern0pt}\isaconst{JEl}\ {\isacharbrackleft}{\kern0pt}{\isacharbrackright}{\kern0pt}\ \isavar{f}\ \isaconst{gpg{\isacharunderscore}{\kern0pt}ctl{\isacharunderscore}{\kern0pt}PiNN}{\isacharparenright}{\kern0pt}\ {\isasymLongrightarrow}\ \isaconst{grk{\isacharunderscore}{\kern0pt}ent}\ {\isasymemptyset}\ {\isacharparenleft}{\kern0pt}\isaconst{dper}\ \isaconst{DN}\ {\isacharparenleft}{\kern0pt}\isaconst{cmApp}\ {\isacharparenleft}{\kern0pt}\isaconst{gmkC}\ {\isacharparenleft}{\kern0pt}\isaconst{gms{\isacharunderscore}{\kern0pt}erO}\ \isavar{f}{\isacharparenright}{\kern0pt}\ {\isacharbrackleft}{\kern0pt}{\isacharbrackright}{\kern0pt}{\isacharparenright}{\kern0pt}\ {\isacharparenleft}{\kern0pt}\isaconst{cmNum}\ {\isacharparenleft}{\kern0pt}\isactrlbold n\isavar{m}{\isacharparenright}{\kern0pt}{\isacharparenright}{\kern0pt}{\isacharparenright}{\kern0pt}\ {\isacharparenleft}{\kern0pt}\isaconst{cmApp}\ {\isacharparenleft}{\kern0pt}\isaconst{gmkC}\ {\isacharparenleft}{\kern0pt}\isaconst{gms{\isacharunderscore}{\kern0pt}erO}\ \isavar{f}{\isacharparenright}{\kern0pt}\ {\isacharbrackleft}{\kern0pt}{\isacharbrackright}{\kern0pt}{\isacharparenright}{\kern0pt}\ {\isacharparenleft}{\kern0pt}\isaconst{cmNum}\ {\isacharparenleft}{\kern0pt}\isactrlbold n\isavar{m}{\isacharparenright}{\kern0pt}{\isacharparenright}{\kern0pt}{\isacharparenright}{\kern0pt}{\isacharparenright}{\kern0pt}}%
}%
\SNIP{Hybrids-Paper-Statements:thm:grk-val-unique-0}{%
\isakeywordONE{thm}\isamarkupfalse%
\ grk{\isacharunderscore}{\kern0pt}val{\isacharunderscore}{\kern0pt}unique%
\isanewline%
}%
\SNIP{Hybrids-Paper-Statements:thm:grk-val-unique-1}{%
\isa{{\isasymlbrakk}\isaconst{grk{\isacharunderscore}{\kern0pt}ent}\ {\isasymemptyset}\ {\isacharparenleft}{\kern0pt}\isaconst{cmVal}\ {\isacharparenleft}{\kern0pt}\isaconst{gmkC}\ \isavar{t}\ {\isacharbrackleft}{\kern0pt}{\isacharbrackright}{\kern0pt}{\isacharparenright}{\kern0pt}\ {\isacharparenleft}{\kern0pt}\isactrlbold n\isavar{a}{\isacharparenright}{\kern0pt}{\isacharparenright}{\kern0pt}{\isacharsemicolon}{\kern0pt}\ \isaconst{grk{\isacharunderscore}{\kern0pt}ent}\ {\isasymemptyset}\ {\isacharparenleft}{\kern0pt}\isaconst{cmVal}\ {\isacharparenleft}{\kern0pt}\isaconst{gmkC}\ \isavar{t}\ {\isacharbrackleft}{\kern0pt}{\isacharbrackright}{\kern0pt}{\isacharparenright}{\kern0pt}\ {\isacharparenleft}{\kern0pt}\isactrlbold n\isavar{b}{\isacharparenright}{\kern0pt}{\isacharparenright}{\kern0pt}{\isasymrbrakk}\ {\isasymLongrightarrow}\ \isavar{a}\ {\isacharequal}{\kern0pt}\ \isavar{b}}%
}%
\SNIP{Hybrids-Paper-Statements:thm:n2pr-grk-anteC-0}{%
\isakeywordONE{thm}\isamarkupfalse%
\ n{\isadigit{2}}pr{\isacharunderscore}{\kern0pt}grk{\isacharunderscore}{\kern0pt}anteC%
\isanewline%
}%
\SNIP{Hybrids-Paper-Statements:thm:n2pr-grk-anteC-1}{%
\isa{\isaconst{n{\isadigit{2}}pr}\ \isaconst{grk{\isacharunderscore}{\kern0pt}anteC}}%
}%
\SNIP{Hybrids-Paper-Statements:thm:n2pr-grk-arC-0}{%
\isakeywordONE{thm}\isamarkupfalse%
\ n{\isadigit{2}}pr{\isacharunderscore}{\kern0pt}grk{\isacharunderscore}{\kern0pt}arC%
\isanewline%
}%
\SNIP{Hybrids-Paper-Statements:thm:n2pr-grk-arC-1}{%
\isa{\isaconst{n{\isadigit{2}}pr}\ \isaconst{grk{\isacharunderscore}{\kern0pt}arC}}%
}%
\SNIP{Hybrids-Paper-Statements:thm:n2pr-ouniv-code-0}{%
\isakeywordONE{thm}\isamarkupfalse%
\ n{\isadigit{2}}pr{\isacharunderscore}{\kern0pt}ouniv{\isacharunderscore}{\kern0pt}code%
\isanewline%
}%
\SNIP{Hybrids-Paper-Statements:thm:n2pr-ouniv-code-1}{%
\isa{\isaconst{n{\isadigit{2}}pr}\ {\isacharparenleft}{\kern0pt}{\isasymlambda}\isabound{x}\ \isabound{y}{\isachardot}{\kern0pt}\ {\isasymlbrace}\isaconst{ouniv}\ \isabound{x}{\isasymrbrace}{\isacharparenright}{\kern0pt}}%
}%
\SNIP{Hybrids-Paper-Statements:thm:n2pr-rkg-Hd-0}{%
\isakeywordONE{thm}\isamarkupfalse%
\ n{\isadigit{2}}pr{\isacharunderscore}{\kern0pt}rkg{\isacharunderscore}{\kern0pt}Hd%
\isanewline%
}%
\SNIP{Hybrids-Paper-Statements:thm:n2pr-rkg-Hd-1}{%
\isa{{\isasymlbrakk}\isaconst{n{\isadigit{2}}pr}\ {\isacharparenleft}{\kern0pt}{\isasymlambda}\isabound{x}\ \isabound{y}{\isachardot}{\kern0pt}\ {\isasymlbrace}\isavar{t}\ \isabound{x}\ \isabound{y}{\isasymrbrace}{\isacharparenright}{\kern0pt}{\isacharsemicolon}{\kern0pt}\ \isaconst{n{\isadigit{2}}pr}\ {\isacharparenleft}{\kern0pt}{\isasymlambda}\isabound{x}\ \isabound{y}{\isachardot}{\kern0pt}\ {\isasymlbrace}\isavar{b}\ \isabound{x}\ \isabound{y}{\isasymrbrace}{\isacharparenright}{\kern0pt}{\isasymrbrakk}\ {\isasymLongrightarrow}\ \isaconst{n{\isadigit{2}}pr}\ {\isacharparenleft}{\kern0pt}{\isasymlambda}\isabound{x}\ \isabound{y}{\isachardot}{\kern0pt}\ {\isasymlbrace}\isaconst{rkg{\isacharunderscore}{\kern0pt}Hd}\ {\isacharparenleft}{\kern0pt}\isavar{t}\ \isabound{x}\ \isabound{y}{\isacharparenright}{\kern0pt}\ {\isacharparenleft}{\kern0pt}\isavar{b}\ \isabound{x}\ \isabound{y}{\isacharparenright}{\kern0pt}{\isasymrbrace}{\isacharparenright}{\kern0pt}}%
}%
\SNIP{Hybrids-Paper-Statements:thm:n2pr-rkr-sp-0}{%
\isakeywordONE{thm}\isamarkupfalse%
\ n{\isadigit{2}}pr{\isacharunderscore}{\kern0pt}rkr{\isacharunderscore}{\kern0pt}sp%
\isanewline%
}%
\SNIP{Hybrids-Paper-Statements:thm:n2pr-rkr-sp-1}{%
\isa{\isaconst{n{\isadigit{2}}pr}\ {\isacharparenleft}{\kern0pt}{\isasymlambda}\isabound{x}\ \isabound{y}{\isachardot}{\kern0pt}\ {\isasymlbrace}\isavar{t}\ \isabound{x}\ \isabound{y}{\isasymrbrace}{\isacharparenright}{\kern0pt}\ {\isasymLongrightarrow}\ \isaconst{n{\isadigit{2}}pr}\ {\isacharparenleft}{\kern0pt}{\isasymlambda}\isabound{x}\ \isabound{y}{\isachardot}{\kern0pt}\ {\isasymlbrace}\isaconst{rkr{\isacharunderscore}{\kern0pt}sp}\ {\isacharparenleft}{\kern0pt}\isavar{t}\ \isabound{x}\ \isabound{y}{\isacharparenright}{\kern0pt}{\isasymrbrace}{\isacharparenright}{\kern0pt}}%
}%
\SNIP{Hybrids-Paper-Statements:thm:n2pr-rku-ante-0}{%
\isakeywordONE{thm}\isamarkupfalse%
\ n{\isadigit{2}}pr{\isacharunderscore}{\kern0pt}rku{\isacharunderscore}{\kern0pt}ante%
\isanewline%
}%
\SNIP{Hybrids-Paper-Statements:thm:n2pr-rku-ante-1}{%
\isa{{\isasymlbrakk}\isaconst{n{\isadigit{2}}pr}\ \isavar{p}{\isacharsemicolon}{\kern0pt}\ \isaconst{n{\isadigit{2}}pr}\ {\isacharparenleft}{\kern0pt}{\isasymlambda}\isabound{x}\ \isabound{y}{\isachardot}{\kern0pt}\ {\isasymlbrace}\isavar{ts}\ \isabound{x}\ \isabound{y}{\isasymrbrace}{\isacharparenright}{\kern0pt}{\isasymrbrakk}\ {\isasymLongrightarrow}\ \isaconst{n{\isadigit{2}}pr}\ {\isacharparenleft}{\kern0pt}{\isasymlambda}\isabound{x}\ \isabound{y}{\isachardot}{\kern0pt}\ {\isasymlbrace}\isaconst{rku{\isacharunderscore}{\kern0pt}ante}\ {\isacharparenleft}{\kern0pt}\isavar{p}\ \isabound{x}\ \isabound{y}{\isacharparenright}{\kern0pt}\ {\isacharparenleft}{\kern0pt}\isavar{ts}\ \isabound{x}\ \isabound{y}{\isacharparenright}{\kern0pt}{\isasymrbrace}{\isacharparenright}{\kern0pt}}%
}%
\SNIP{Hybrids-Paper-Statements:thm:n2pr-rku-ar-0}{%
\isakeywordONE{thm}\isamarkupfalse%
\ n{\isadigit{2}}pr{\isacharunderscore}{\kern0pt}rku{\isacharunderscore}{\kern0pt}ar%
\isanewline%
}%
\SNIP{Hybrids-Paper-Statements:thm:n2pr-rku-ar-1}{%
\isa{\isaconst{n{\isadigit{2}}pr}\ \isavar{p}\ {\isasymLongrightarrow}\ \isaconst{n{\isadigit{2}}pr}\ {\isacharparenleft}{\kern0pt}{\isasymlambda}\isabound{x}\ \isabound{y}{\isachardot}{\kern0pt}\ \isaconst{rku{\isacharunderscore}{\kern0pt}ar}\ {\isacharparenleft}{\kern0pt}\isavar{p}\ \isabound{x}\ \isabound{y}{\isacharparenright}{\kern0pt}{\isacharparenright}{\kern0pt}}%
}%
\SNIP{Hybrids-Paper-Statements:thm:n2pr-rku-good-0}{%
\isakeywordONE{thm}\isamarkupfalse%
\ n{\isadigit{2}}pr{\isacharunderscore}{\kern0pt}rku{\isacharunderscore}{\kern0pt}good%
\isanewline%
}%
\SNIP{Hybrids-Paper-Statements:thm:n2pr-rku-good-1}{%
\isa{\isaconst{n{\isadigit{2}}pr}\ \isavar{p}\ {\isasymLongrightarrow}\ \isaconst{n{\isadigit{2}}pr}\ {\isacharparenleft}{\kern0pt}{\isasymlambda}\isabound{x}\ \isabound{y}{\isachardot}{\kern0pt}\ {\isasymlbrace}\isaconst{rku{\isacharunderscore}{\kern0pt}good}\ {\isacharparenleft}{\kern0pt}\isavar{p}\ \isabound{x}\ \isabound{y}{\isacharparenright}{\kern0pt}{\isasymrbrace}{\isacharparenright}{\kern0pt}}%
}%
\SNIP{Hybrids-Paper-Statements:thm:n2pr-rku-mem-0}{%
\isakeywordONE{thm}\isamarkupfalse%
\ n{\isadigit{2}}pr{\isacharunderscore}{\kern0pt}rku{\isacharunderscore}{\kern0pt}mem%
\isanewline%
}%
\SNIP{Hybrids-Paper-Statements:thm:n2pr-rku-mem-1}{%
\isa{\isaconst{n{\isadigit{2}}pr}\ \isavar{p}\ {\isasymLongrightarrow}\ \isaconst{n{\isadigit{2}}pr}\ {\isacharparenleft}{\kern0pt}{\isasymlambda}\isabound{x}\ \isabound{y}{\isachardot}{\kern0pt}\ {\isasymlbrace}\isavar{p}\ \isabound{x}\ \isabound{y}\ {\isasymin}\ \isaconst{rku{\isacharunderscore}{\kern0pt}E}{\isasymrbrace}{\isacharparenright}{\kern0pt}}%
}%
\SNIP{Hybrids-Paper-Statements:thm:n2pr-rsxT-code-0}{%
\isakeywordONE{thm}\isamarkupfalse%
\ n{\isadigit{2}}pr{\isacharunderscore}{\kern0pt}rsxT{\isacharunderscore}{\kern0pt}code%
\isanewline%
}%
\SNIP{Hybrids-Paper-Statements:thm:n2pr-rsxT-code-1}{%
\isa{\isaconst{n{\isadigit{2}}pr}\ {\isacharparenleft}{\kern0pt}{\isasymlambda}\isabound{x}\ \isabound{y}{\isachardot}{\kern0pt}\ {\isasymlbrace}\isaconst{rsxT}\ \isabound{x}{\isasymrbrace}{\isacharparenright}{\kern0pt}}%
}%
\SNIP{Hybrids-Paper-Statements:thm:ofam-app-osr-0}{%
\isakeywordONE{thm}\isamarkupfalse%
\ ofam{\isacharunderscore}{\kern0pt}app{\isacharunderscore}{\kern0pt}osr%
\isanewline%
}%
\SNIP{Hybrids-Paper-Statements:thm:ofam-app-osr-1}{%
\isa{{\isasymexists}\isabound{s}{\isachardot}{\kern0pt}\ \isaconst{osr}\ \isabound{s}\ {\isacharparenleft}{\kern0pt}\isaconst{ofam}\ \isavar{x}\ \isactrlbold {\isasymcdot}\ {\isacharparenleft}{\kern0pt}\isactrlbold n\isavar{n}{\isacharparenright}{\kern0pt}{\isacharparenright}{\kern0pt}\ {\isasymlbrace}\isaconst{sfApp}\ {\isasymlangle}\isavar{x}{\isacharcomma}{\kern0pt}\isavar{x}{\isasymrangle}\ \isavar{n}\ {\isacharequal}{\kern0pt}\ {\isadigit{0}}{\isasymrbrace}}%
}%
\SNIP{Hybrids-Paper-Statements:thm:ofam-inst-iff-0}{%
\isakeywordONE{thm}\isamarkupfalse%
\ ofam{\isacharunderscore}{\kern0pt}inst{\isacharunderscore}{\kern0pt}iff%
\isanewline%
}%
\SNIP{Hybrids-Paper-Statements:thm:ofam-inst-iff-1}{%
\isa{{\isacharparenleft}{\kern0pt}{\isasymemptyset}\ {\isasymturnstile}\ \isaconst{ofam}\ \isavar{x}\ \isactrlbold {\isasymcdot}\ {\isacharparenleft}{\kern0pt}\isactrlbold n\isavar{n}{\isacharparenright}{\kern0pt}{\isacharparenright}{\kern0pt}\ {\isacharequal}{\kern0pt}\ {\isacharparenleft}{\kern0pt}\isaconst{sfApp}\ {\isasymlangle}\isavar{x}{\isacharcomma}{\kern0pt}\isavar{x}{\isasymrangle}\ \isavar{n}\ {\isacharequal}{\kern0pt}\ {\isadigit{0}}{\isacharparenright}{\kern0pt}}%
}%
\SNIP{Hybrids-Paper-Statements:thm:osr-notT-0}{%
\isakeywordONE{thm}\isamarkupfalse%
\ osr{\isacharunderscore}{\kern0pt}notT%
\isanewline%
}%
\SNIP{Hybrids-Paper-Statements:thm:osr-notT-1}{%
\isa{\isaconst{osr}\ \isavar{s}\ \isavar{a}\ {\isasymlbrace}\isaconst{False}{\isasymrbrace}\ {\isasymLongrightarrow}\ \isaconst{osr}\ {\isacharparenleft}{\kern0pt}\isaconst{Suc}\ \isavar{s}{\isacharparenright}{\kern0pt}\ {\isacharparenleft}{\kern0pt}\isactrlbold {\isasymnot}\isavar{a}{\isacharparenright}{\kern0pt}\ {\isasymlbrace}\isaconst{True}{\isasymrbrace}}%
}%
\SNIP{Hybrids-Paper-Statements:thm:osr-orF-0}{%
\isakeywordONE{thm}\isamarkupfalse%
\ osr{\isacharunderscore}{\kern0pt}orF%
\isanewline%
}%
\SNIP{Hybrids-Paper-Statements:thm:osr-orF-1}{%
\isa{{\isasymlbrakk}\isaconst{osr}\ \isavar{s}\ \isavar{a}\ {\isasymlbrace}\isaconst{False}{\isasymrbrace}{\isacharsemicolon}{\kern0pt}\ \isaconst{osr}\ \isavar{s}\ \isavar{b}\ {\isasymlbrace}\isaconst{False}{\isasymrbrace}{\isasymrbrakk}\ {\isasymLongrightarrow}\ \isaconst{osr}\ {\isacharparenleft}{\kern0pt}\isaconst{Suc}\ \isavar{s}{\isacharparenright}{\kern0pt}\ {\isacharparenleft}{\kern0pt}\isavar{a}\ \isactrlbold {\isasymor}\ \isavar{b}{\isacharparenright}{\kern0pt}\ {\isasymlbrace}\isaconst{False}{\isasymrbrace}}%
}%
\SNIP{Hybrids-Paper-Statements:thm:osr-orT1-0}{%
\isakeywordONE{thm}\isamarkupfalse%
\ osr{\isacharunderscore}{\kern0pt}orT{\isadigit{1}}%
\isanewline%
}%
\SNIP{Hybrids-Paper-Statements:thm:osr-orT1-1}{%
\isa{\isaconst{osr}\ \isavar{s}\ \isavar{a}\ {\isasymlbrace}\isaconst{True}{\isasymrbrace}\ {\isasymLongrightarrow}\ \isaconst{osr}\ {\isacharparenleft}{\kern0pt}\isaconst{Suc}\ \isavar{s}{\isacharparenright}{\kern0pt}\ {\isacharparenleft}{\kern0pt}\isavar{a}\ \isactrlbold {\isasymor}\ \isavar{b}{\isacharparenright}{\kern0pt}\ {\isasymlbrace}\isaconst{True}{\isasymrbrace}}%
}%
\SNIP{Hybrids-Paper-Statements:thm:osr-orT2-0}{%
\isakeywordONE{thm}\isamarkupfalse%
\ osr{\isacharunderscore}{\kern0pt}orT{\isadigit{2}}%
\isanewline%
}%
\SNIP{Hybrids-Paper-Statements:thm:osr-orT2-1}{%
\isa{\isaconst{osr}\ \isavar{s}\ \isavar{b}\ {\isasymlbrace}\isaconst{True}{\isasymrbrace}\ {\isasymLongrightarrow}\ \isaconst{osr}\ {\isacharparenleft}{\kern0pt}\isaconst{Suc}\ \isavar{s}{\isacharparenright}{\kern0pt}\ {\isacharparenleft}{\kern0pt}\isavar{a}\ \isactrlbold {\isasymor}\ \isavar{b}{\isacharparenright}{\kern0pt}\ {\isasymlbrace}\isaconst{True}{\isasymrbrace}}%
}%
\SNIP{Hybrids-Paper-Statements:thm:renp-ouniv-0}{%
\isakeywordONE{thm}\isamarkupfalse%
\ renp{\isacharunderscore}{\kern0pt}ouniv%
\isanewline%
}%
\SNIP{Hybrids-Paper-Statements:thm:renp-ouniv-1}{%
\isa{\isaconst{renp}\ {\isacharparenleft}{\kern0pt}{\isasymlambda}\isabound{x}{\isachardot}{\kern0pt}\ {\isasymemptyset}\ {\isasymturnstile}\ \isaconst{ouniv}\ \isabound{x}{\isacharparenright}{\kern0pt}}%
}%
\SNIP{Hybrids-Paper-Statements:thm:rga-complete-val-0}{%
\isakeywordONE{thm}\isamarkupfalse%
\ rga{\isacharunderscore}{\kern0pt}complete{\isacharunderscore}{\kern0pt}val%
\isanewline%
}%
\SNIP{Hybrids-Paper-Statements:thm:rga-complete-val-1}{%
\isa{{\isasymlbrakk}\isaconst{osr}\ \isavar{s}\ \isavar{a}\ \isavar{r}{\isacharsemicolon}{\kern0pt}\ \isaconst{wft}\ \isavar{a}{\isasymrbrakk}\ {\isasymLongrightarrow}\ {\isasymemptyset}\ {\isasymturnstile}\ \isavar{a}\ \isactrlbold {\isacharequal}{\kern0pt}\ \isactrlbold n\isavar{r}}%
}%
\SNIP{Hybrids-Paper-Statements:thm:rk0-EI-0}{%
\isakeywordONE{thm}\isamarkupfalse%
\ rk{\isadigit{0}}{\isacharunderscore}{\kern0pt}EI%
\isanewline%
}%
\SNIP{Hybrids-Paper-Statements:thm:rk0-EI-1}{%
\isa{{\isasymlbrakk}\isavar{k}\ {\isasymin}\ \isavar{E}{\isacharsemicolon}{\kern0pt}\ \isaconst{length}\ \isavar{ts}\ {\isacharequal}{\kern0pt}\ \isavar{ar}\ \isavar{k}{\isacharsemicolon}{\kern0pt}\ \isaconst{wftx}\ \isavar{E}\ {\isacharparenleft}{\kern0pt}\isaconst{sri{\isacharunderscore}{\kern0pt}tab{\isachardot}{\kern0pt}sri{\isacharunderscore}{\kern0pt}F}\ \isavar{k}\ \isavar{ts}\ \isavar{b}{\isacharparenright}{\kern0pt}{\isacharsemicolon}{\kern0pt}\ \isavar{P}\ {\isasymC}{\isasymlbrakk}\isavar{{\isasymGamma}}\ {\isasymturnstile}\ \isaconst{sri{\isacharunderscore}{\kern0pt}tab{\isachardot}{\kern0pt}sri{\isacharunderscore}{\kern0pt}F}\ \isavar{k}\ \isavar{ts}\ \isavar{b}{\isasymrbrakk}{\isacharsemicolon}{\kern0pt}\ \isavar{P}\ {\isasymC}{\isasymlbrakk}\isavar{{\isasymGamma}}\ {\isasymturnstile}\ \isavar{ante}\ \isavar{k}\ \isavar{ts}{\isasymrbrakk}{\isasymrbrakk}\ {\isasymLongrightarrow}\ \isaconst{sri{\isacharunderscore}{\kern0pt}tab{\isachardot}{\kern0pt}sri{\isacharunderscore}{\kern0pt}E}\ \isavar{E}\ \isavar{ar}\ \isavar{ante}\ \isavar{P}\ \isavar{{\isasymGamma}}\ \isavar{b}}%
}%
\SNIP{Hybrids-Paper-Statements:thm:rk0-II-0}{%
\isakeywordONE{thm}\isamarkupfalse%
\ rk{\isadigit{0}}{\isacharunderscore}{\kern0pt}II%
\isanewline%
}%
\SNIP{Hybrids-Paper-Statements:thm:rk0-II-1}{%
\isa{{\isasymlbrakk}\isavar{k}\ {\isasymin}\ \isavar{E}{\isacharsemicolon}{\kern0pt}\ \isaconst{length}\ \isavar{ts}\ {\isacharequal}{\kern0pt}\ \isavar{ar}\ \isavar{k}{\isacharsemicolon}{\kern0pt}\ \isaconst{wftx}\ \isavar{E}\ {\isacharparenleft}{\kern0pt}\isaconst{sri{\isacharunderscore}{\kern0pt}tab{\isachardot}{\kern0pt}sri{\isacharunderscore}{\kern0pt}F}\ \isavar{k}\ \isavar{ts}\ \isavar{b}{\isacharparenright}{\kern0pt}{\isacharsemicolon}{\kern0pt}\ {\isasymforall}\isabound{t}{\isasymin}\isaconst{set}\ \isavar{ts}{\isachardot}{\kern0pt}\ \isavar{P}\ {\isasymC}{\isasymlbrakk}\isavar{{\isasymGamma}}\ {\isasymturnstile}\ \isabound{t}\ \isactrlbold N{\isasymrbrakk}{\isacharsemicolon}{\kern0pt}\ \isavar{P}\ {\isasymC}{\isasymlbrakk}\isavar{ante}\ \isavar{k}\ \isavar{ts}\ {\isasymtriangleright}\ \isavar{{\isasymGamma}}\ {\isasymturnstile}\ \isavar{b}{\isasymrbrakk}{\isasymrbrakk}\ {\isasymLongrightarrow}\ \isaconst{sri{\isacharunderscore}{\kern0pt}tab{\isachardot}{\kern0pt}sri{\isacharunderscore}{\kern0pt}I}\ \isavar{E}\ \isavar{ar}\ \isavar{ante}\ \isavar{P}\ \isavar{{\isasymGamma}}\ {\isacharparenleft}{\kern0pt}\isaconst{sri{\isacharunderscore}{\kern0pt}tab{\isachardot}{\kern0pt}sri{\isacharunderscore}{\kern0pt}F}\ \isavar{k}\ \isavar{ts}\ \isavar{b}{\isacharparenright}{\kern0pt}}%
}%
\SNIP{Hybrids-Paper-Statements:thm:rk0-derives-0}{%
\isakeywordONE{thm}\isamarkupfalse%
\ rk{\isadigit{0}}{\isacharunderscore}{\kern0pt}derives%
\isanewline%
}%
\SNIP{Hybrids-Paper-Statements:thm:rk0-derives-1}{%
\isa{\isaconst{sri{\isacharunderscore}{\kern0pt}host{\isachardot}{\kern0pt}sri{\isacharunderscore}{\kern0pt}derives}\ \isavar{E}\ \isavar{ar}\ \isavar{ante}\ \isavar{X}\ {\isacharparenleft}{\kern0pt}{\isasymlambda}{\isacharunderscore}{\kern0pt}\ {\isacharunderscore}{\kern0pt}{\isachardot}{\kern0pt}\ {\isacharbrackleft}{\kern0pt}{\isacharbrackright}{\kern0pt}{\isacharparenright}{\kern0pt}\ \isavar{P}\ \isavar{{\isasymGamma}}\ \isavar{c}\ {\isacharequal}{\kern0pt}\ {\isacharparenleft}{\kern0pt}\isavar{P}\ {\isasymD}{\isasymlbrakk}\isavar{{\isasymGamma}}\ {\isasymturnstile}\ \isavar{c}{\isasymrbrakk}\ {\isasymor}\ \isaconst{sri{\isacharunderscore}{\kern0pt}tab{\isachardot}{\kern0pt}sri{\isacharunderscore}{\kern0pt}wrows}\ \isavar{E}\ \isavar{P}\ \isavar{{\isasymGamma}}\ \isavar{c}\ {\isasymor}\ \isaconst{sri{\isacharunderscore}{\kern0pt}tab{\isachardot}{\kern0pt}sri{\isacharunderscore}{\kern0pt}nind}\ \isavar{E}\ \isavar{P}\ \isavar{{\isasymGamma}}\ \isavar{c}\ {\isasymor}\ \isaconst{sri{\isacharunderscore}{\kern0pt}tab{\isachardot}{\kern0pt}sri{\isacharunderscore}{\kern0pt}I}\ \isavar{E}\ \isavar{ar}\ \isavar{ante}\ \isavar{P}\ \isavar{{\isasymGamma}}\ \isavar{c}\ {\isasymor}\ \isaconst{sri{\isacharunderscore}{\kern0pt}tab{\isachardot}{\kern0pt}sri{\isacharunderscore}{\kern0pt}E}\ \isavar{E}\ \isavar{ar}\ \isavar{ante}\ \isavar{P}\ \isavar{{\isasymGamma}}\ \isavar{c}\ {\isasymor}\ \isavar{X}\ \isavar{P}\ \isavar{{\isasymGamma}}\ \isavar{c}{\isacharparenright}{\kern0pt}}%
}%
\SNIP{Hybrids-Paper-Statements:thm:rkg-HT-eT-0}{%
\isakeywordONE{thm}\isamarkupfalse%
\ rkg{\isacharunderscore}{\kern0pt}HT{\isacharunderscore}{\kern0pt}eT%
\isanewline%
}%
\SNIP{Hybrids-Paper-Statements:thm:rkg-HT-eT-1}{%
\isa{\isaconst{rkg{\isacharunderscore}{\kern0pt}HT}\ {\isacharparenleft}{\kern0pt}\isaconst{rkg{\isacharunderscore}{\kern0pt}eT}\ \isavar{D}{\isacharparenright}{\kern0pt}\ {\isacharequal}{\kern0pt}\ \isaconst{rktHT}\ \isaconst{grk{\isacharunderscore}{\kern0pt}imp}\ \isavar{D}}%
}%
\SNIP{Hybrids-Paper-Statements:thm:rkg-Hd-eT-0}{%
\isakeywordONE{thm}\isamarkupfalse%
\ rkg{\isacharunderscore}{\kern0pt}Hd{\isacharunderscore}{\kern0pt}eT%
\isanewline%
}%
\SNIP{Hybrids-Paper-Statements:thm:rkg-Hd-eT-1}{%
\isa{\isaconst{rkg{\isacharunderscore}{\kern0pt}Hd}\ {\isacharparenleft}{\kern0pt}\isaconst{rkg{\isacharunderscore}{\kern0pt}eT}\ \isavar{A}{\isacharparenright}{\kern0pt}\ \isavar{b}\ {\isacharequal}{\kern0pt}\ \isaconst{grk{\isacharunderscore}{\kern0pt}imp}\ {\isacharparenleft}{\kern0pt}\isaconst{rim{\isacharunderscore}{\kern0pt}Dc}\ \isavar{A}{\isacharparenright}{\kern0pt}\ {\isacharparenleft}{\kern0pt}\isaconst{trmVar}\ {\isadigit{2}}{\isacharparenright}{\kern0pt}\ {\isacharparenleft}{\kern0pt}\isaconst{trmVar}\ {\isadigit{1}}{\isacharparenright}{\kern0pt}\ \isactrlbold v\isactrlsub {\isadigit{0}}\ {\isacharparenleft}{\kern0pt}\isaconst{map}\ \isaconst{rktV{\isadigit{5}}}\ {\isacharparenleft}{\kern0pt}\isaconst{rim{\isacharunderscore}{\kern0pt}U}\ \isavar{A}{\isacharparenright}{\kern0pt}{\isacharparenright}{\kern0pt}\ \isavar{b}}%
}%
\SNIP{Hybrids-Paper-Statements:thm:rkg-MT-eT-0}{%
\isakeywordONE{thm}\isamarkupfalse%
\ rkg{\isacharunderscore}{\kern0pt}MT{\isacharunderscore}{\kern0pt}eT%
\isanewline%
}%
\SNIP{Hybrids-Paper-Statements:thm:rkg-MT-eT-1}{%
\isa{\isaconst{rkg{\isacharunderscore}{\kern0pt}MT}\ {\isacharparenleft}{\kern0pt}\isaconst{rkg{\isacharunderscore}{\kern0pt}eT}\ \isavar{D}{\isacharparenright}{\kern0pt}\ {\isacharequal}{\kern0pt}\ \isaconst{rktMT}\ \isavar{D}}%
}%
\SNIP{Hybrids-Paper-Statements:thm:rkg-RT-eT-0}{%
\isakeywordONE{thm}\isamarkupfalse%
\ rkg{\isacharunderscore}{\kern0pt}RT{\isacharunderscore}{\kern0pt}eT%
\isanewline%
}%
\SNIP{Hybrids-Paper-Statements:thm:rkg-RT-eT-1}{%
\isa{\isaconst{rkg{\isacharunderscore}{\kern0pt}RT}\ {\isacharparenleft}{\kern0pt}\isaconst{rkg{\isacharunderscore}{\kern0pt}eT}\ \isavar{D}{\isacharparenright}{\kern0pt}\ {\isacharequal}{\kern0pt}\ \isaconst{rktT}\ \isaconst{grk{\isacharunderscore}{\kern0pt}imp}\ \isavar{D}}%
}%
\SNIP{Hybrids-Paper-Statements:thm:rkg-TT-eO-0}{%
\isakeywordONE{thm}\isamarkupfalse%
\ rkg{\isacharunderscore}{\kern0pt}TT{\isacharunderscore}{\kern0pt}eO%
\isanewline%
}%
\SNIP{Hybrids-Paper-Statements:thm:rkg-TT-eO-1}{%
\isa{\isaconst{rkg{\isacharunderscore}{\kern0pt}TT}\ {\isacharparenleft}{\kern0pt}\isaconst{rkg{\isacharunderscore}{\kern0pt}eO}\ \isavar{t}{\isacharparenright}{\kern0pt}\ {\isacharequal}{\kern0pt}\ \isaconst{rkt{\isacharunderscore}{\kern0pt}TT}\ \isavar{t}}%
}%
\SNIP{Hybrids-Paper-Statements:thm:rkg-gT-eO-0}{%
\isakeywordONE{thm}\isamarkupfalse%
\ rkg{\isacharunderscore}{\kern0pt}gT{\isacharunderscore}{\kern0pt}eO%
\isanewline%
}%
\SNIP{Hybrids-Paper-Statements:thm:rkg-gT-eO-1}{%
\isa{\isaconst{rkg{\isacharunderscore}{\kern0pt}gT}\ {\isacharparenleft}{\kern0pt}\isaconst{rkg{\isacharunderscore}{\kern0pt}eO}\ \isavar{t}{\isacharparenright}{\kern0pt}\ {\isacharequal}{\kern0pt}\ \isaconst{rkt{\isacharunderscore}{\kern0pt}gT}\ \isavar{t}}%
}%
\SNIP{Hybrids-Paper-Statements:thm:rkr-n2pr-hstepx-0}{%
\isakeywordONE{thm}\isamarkupfalse%
\ rkr{\isacharunderscore}{\kern0pt}n{\isadigit{2}}pr{\isacharunderscore}{\kern0pt}hstepx%
\isanewline%
}%
\SNIP{Hybrids-Paper-Statements:thm:rkr-n2pr-hstepx-1}{%
\isa{{\isasymlbrakk}{\isasymAnd}\isabound{p}{\isachardot}{\kern0pt}\ \isaconst{n{\isadigit{2}}pr}\ \isabound{p}\ {\isasymLongrightarrow}\ \isaconst{n{\isadigit{2}}pr}\ {\isacharparenleft}{\kern0pt}{\isasymlambda}\isabound{x}\ \isabound{y}{\isachardot}{\kern0pt}\ {\isasymlbrace}\isabound{p}\ \isabound{x}\ \isabound{y}\ {\isasymin}\ \isavar{E}{\isasymrbrace}{\isacharparenright}{\kern0pt}{\isacharsemicolon}{\kern0pt}\ \isaconst{n{\isadigit{2}}pr}\ {\isacharparenleft}{\kern0pt}{\isasymlambda}\isabound{x}\ \isabound{y}{\isachardot}{\kern0pt}\ {\isasymlbrace}\isavar{c}\ \isabound{x}\ \isabound{y}{\isasymrbrace}{\isacharparenright}{\kern0pt}{\isacharsemicolon}{\kern0pt}\ \isaconst{n{\isadigit{2}}pr}\ {\isacharparenleft}{\kern0pt}{\isasymlambda}\isabound{x}\ \isabound{y}{\isachardot}{\kern0pt}\ {\isasymlbrace}\isavar{c{\isacharprime}{\kern0pt}}\ \isabound{x}\ \isabound{y}{\isasymrbrace}{\isacharparenright}{\kern0pt}{\isasymrbrakk}\ {\isasymLongrightarrow}\ \isaconst{n{\isadigit{2}}pr}\ {\isacharparenleft}{\kern0pt}{\isasymlambda}\isabound{x}\ \isabound{y}{\isachardot}{\kern0pt}\ {\isasymlbrace}\isaconst{hstepx}\ \isavar{E}\ {\isacharparenleft}{\kern0pt}\isavar{c}\ \isabound{x}\ \isabound{y}{\isacharparenright}{\kern0pt}\ {\isacharparenleft}{\kern0pt}\isavar{c{\isacharprime}{\kern0pt}}\ \isabound{x}\ \isabound{y}{\isacharparenright}{\kern0pt}{\isasymrbrace}{\isacharparenright}{\kern0pt}}%
}%
\SNIP{Hybrids-Paper-Statements:thm:rkr-ofam-inst-refute-0}{%
\isakeywordONE{thm}\isamarkupfalse%
\ rkr{\isacharunderscore}{\kern0pt}ofam{\isacharunderscore}{\kern0pt}inst{\isacharunderscore}{\kern0pt}refute%
\isanewline%
}%
\SNIP{Hybrids-Paper-Statements:thm:rkr-ofam-inst-refute-1}{%
\isa{\isaconst{sfApp}\ {\isasymlangle}\isavar{x}{\isacharcomma}{\kern0pt}\isavar{x}{\isasymrangle}\ \isavar{n}\ {\isasymnoteq}\ {\isadigit{0}}\ {\isasymLongrightarrow}\ {\isasymemptyset}\ {\isasymturnstile}\ \isactrlbold {\isasymnot}\isaconst{ofam}\ \isavar{x}\ \isactrlbold {\isasymcdot}\ {\isacharparenleft}{\kern0pt}\isactrlbold n\isavar{n}{\isacharparenright}{\kern0pt}}%
}%
\SNIP{Hybrids-Paper-Statements:thm:rkt-ccode-cc-0}{%
\isakeywordONE{thm}\isamarkupfalse%
\ rkt{\isacharunderscore}{\kern0pt}ccode{\isacharunderscore}{\kern0pt}cc%
\isanewline%
}%
\SNIP{Hybrids-Paper-Statements:thm:rkt-ccode-cc-1}{%
\isa{\isaconst{ccode}\ {\isacharparenleft}{\kern0pt}\isaconst{gmk{\isacharunderscore}{\kern0pt}cc}\ \isavar{f}\ \isavar{t}{\isacharparenright}{\kern0pt}\ {\isacharequal}{\kern0pt}\ \isaconst{rkt{\isacharunderscore}{\kern0pt}sf}\ \isavar{f}\ {\isasymdownharpoonleft}\ \isaconst{rkt{\isacharunderscore}{\kern0pt}TT}\ \isavar{t}}%
}%
\SNIP{Hybrids-Paper-Statements:thm:rkt-gmkC-tmpl-0}{%
\isakeywordONE{thm}\isamarkupfalse%
\ rkt{\isacharunderscore}{\kern0pt}gmkC{\isacharunderscore}{\kern0pt}tmpl%
\isanewline%
}%
\SNIP{Hybrids-Paper-Statements:thm:rkt-gmkC-tmpl-1}{%
\isa{\isaconst{gmkC}\ \isavar{t}\ \isavar{{\isasymrho}}\ {\isacharequal}{\kern0pt}\ \isaconst{cmLk}\ \isavar{{\isasymrho}}\ {\isasymdownharpoonleft}\ \isaconst{rkt{\isacharunderscore}{\kern0pt}gT}\ \isavar{t}}%
}%
\SNIP{Hybrids-Paper-Statements:thm:rkt-hyp-tmpl-0}{%
\isakeywordONE{thm}\isamarkupfalse%
\ rkt{\isacharunderscore}{\kern0pt}hyp{\isacharunderscore}{\kern0pt}tmpl%
\isanewline%
}%
\SNIP{Hybrids-Paper-Statements:thm:rkt-hyp-tmpl-1}{%
\isa{\isaconst{rim{\isacharunderscore}{\kern0pt}impS}\ \isavar{imp}\ {\isasymLongrightarrow}\ \isaconst{rim{\isacharunderscore}{\kern0pt}hyp}\ \isavar{imp}\ \isavar{D}\ \isaconst{gmsV}\ \isavar{{\isasymrho}}\ \isavar{x}\ \isavar{x{\isacharprime}{\kern0pt}}\ \isavar{w}\ {\isacharequal}{\kern0pt}\ \isaconst{rktM}\ \isavar{x}\ \isavar{x{\isacharprime}{\kern0pt}}\ \isavar{w}\ \isavar{{\isasymrho}}\ {\isasymdownharpoonleft}\ \isaconst{rktHT}\ \isavar{imp}\ \isavar{D}}%
}%
\SNIP{Hybrids-Paper-Statements:thm:rkt-mat-tmpl-0}{%
\isakeywordONE{thm}\isamarkupfalse%
\ rkt{\isacharunderscore}{\kern0pt}mat{\isacharunderscore}{\kern0pt}tmpl%
\isanewline%
}%
\SNIP{Hybrids-Paper-Statements:thm:rkt-mat-tmpl-1}{%
\isa{\isaconst{gmk{\isacharunderscore}{\kern0pt}mat}\ \isavar{D}\ \isaconst{gmsV}\ \isavar{{\isasymrho}}\ \isavar{x}\ \isavar{x{\isacharprime}{\kern0pt}}\ \isavar{w}\ {\isacharequal}{\kern0pt}\ \isaconst{rktM}\ \isavar{x}\ \isavar{x{\isacharprime}{\kern0pt}}\ \isavar{w}\ \isavar{{\isasymrho}}\ {\isasymdownharpoonleft}\ \isaconst{rktMT}\ \isavar{D}}%
}%
\SNIP{Hybrids-Paper-Statements:thm:rkt-per-tmpl-0}{%
\isakeywordONE{thm}\isamarkupfalse%
\ rkt{\isacharunderscore}{\kern0pt}per{\isacharunderscore}{\kern0pt}tmpl%
\isanewline%
}%
\SNIP{Hybrids-Paper-Statements:thm:rkt-per-tmpl-1}{%
\isa{\isaconst{rim{\isacharunderscore}{\kern0pt}impS}\ \isavar{imp}\ {\isasymLongrightarrow}\ \isaconst{rim{\isacharunderscore}{\kern0pt}per}\ \isavar{imp}\ \isavar{D}\ \isaconst{gmsV}\ \isavar{{\isasymrho}}\ \isavar{z}\ \isavar{z{\isacharprime}{\kern0pt}}\ {\isacharequal}{\kern0pt}\ \isaconst{rktP}\ \isavar{z}\ \isavar{z{\isacharprime}{\kern0pt}}\ \isavar{{\isasymrho}}\ {\isasymdownharpoonleft}\ \isaconst{rktT}\ \isavar{imp}\ \isavar{D}}%
}%
\SNIP{Hybrids-Paper-Statements:thm:rku-ante-good-0}{%
\isakeywordONE{thm}\isamarkupfalse%
\ rku{\isacharunderscore}{\kern0pt}ante{\isacharunderscore}{\kern0pt}good%
\isanewline%
}%
\SNIP{Hybrids-Paper-Statements:thm:rku-ante-good-1}{%
\isa{{\isasymlbrakk}\isaconst{rku{\isacharunderscore}{\kern0pt}good}\ \isavar{k}{\isacharsemicolon}{\kern0pt}\ \isaconst{length}\ \isavar{ts}\ {\isacharequal}{\kern0pt}\ \isaconst{rku{\isacharunderscore}{\kern0pt}ar}\ \isavar{k}{\isasymrbrakk}\ {\isasymLongrightarrow}\ \isaconst{rku{\isacharunderscore}{\kern0pt}ante}\ \isavar{k}\ \isavar{ts}\ {\isacharequal}{\kern0pt}\ \isaconst{trm{\isacharunderscore}{\kern0pt}subf}\ {\isacharparenleft}{\kern0pt}\isaconst{rku{\isacharunderscore}{\kern0pt}slf}\ \isavar{ts}{\isacharparenright}{\kern0pt}\ {\isacharparenleft}{\kern0pt}\isaconst{rku{\isacharunderscore}{\kern0pt}T}\ \isavar{k}{\isacharparenright}{\kern0pt}}%
}%
\SNIP{Hybrids-Paper-Statements:thm:rku-entails-re-0}{%
\isakeywordONE{thm}\isamarkupfalse%
\ rku{\isacharunderscore}{\kern0pt}entails{\isacharunderscore}{\kern0pt}re%
\isanewline%
}%
\SNIP{Hybrids-Paper-Statements:thm:rku-entails-re-1}{%
\isa{\isaconst{renp}\ {\isacharparenleft}{\kern0pt}{\isasymlambda}\isabound{z}{\isachardot}{\kern0pt}\ \isaconst{prf{\isacharunderscore}{\kern0pt}derives{\isachardot}{\kern0pt}entails}\ {\isacharparenleft}{\kern0pt}\isaconst{sri{\isacharunderscore}{\kern0pt}host{\isachardot}{\kern0pt}sri{\isacharunderscore}{\kern0pt}derives}\ \isaconst{rku{\isacharunderscore}{\kern0pt}E}\ \isaconst{rku{\isacharunderscore}{\kern0pt}ar}\ \isaconst{rku{\isacharunderscore}{\kern0pt}ante}\ \isaconst{sri{\isacharunderscore}{\kern0pt}noX}\ {\isacharparenleft}{\kern0pt}{\isasymlambda}{\isacharunderscore}{\kern0pt}\ {\isacharunderscore}{\kern0pt}{\isachardot}{\kern0pt}\ {\isacharbrackleft}{\kern0pt}{\isacharbrackright}{\kern0pt}{\isacharparenright}{\kern0pt}{\isacharparenright}{\kern0pt}\ {\isacharparenleft}{\kern0pt}\isaconst{decode}\ {\isacharparenleft}{\kern0pt}\isaconst{cpx}\ \isabound{z}{\isacharparenright}{\kern0pt}{\isacharparenright}{\kern0pt}\ {\isacharparenleft}{\kern0pt}\isaconst{decode}\ {\isacharparenleft}{\kern0pt}\isaconst{cpy}\ \isabound{z}{\isacharparenright}{\kern0pt}{\isacharparenright}{\kern0pt}{\isacharparenright}{\kern0pt}}%
}%
\SNIP{Hybrids-Paper-Statements:thm:rku-halting-undecided-0}{%
\isakeywordONE{thm}\isamarkupfalse%
\ rku{\isacharunderscore}{\kern0pt}halting{\isacharunderscore}{\kern0pt}undecided%
\isanewline%
}%
\SNIP{Hybrids-Paper-Statements:thm:rku-halting-undecided-1}{%
\isa{{\isasymexists}\isabound{x}{\isachardot}{\kern0pt}\ \isabound{x}\ {\isasymin}\ {\isacharminus}{\kern0pt}\ \isaconst{diagK}\ {\isasymand}\ {\isasymnot}\ \isaconst{prf{\isacharunderscore}{\kern0pt}derives{\isachardot}{\kern0pt}entails}\ {\isacharparenleft}{\kern0pt}\isaconst{sri{\isacharunderscore}{\kern0pt}host{\isachardot}{\kern0pt}sri{\isacharunderscore}{\kern0pt}derives}\ \isaconst{rku{\isacharunderscore}{\kern0pt}E}\ \isaconst{rku{\isacharunderscore}{\kern0pt}ar}\ \isaconst{rku{\isacharunderscore}{\kern0pt}ante}\ \isaconst{sri{\isacharunderscore}{\kern0pt}noX}\ {\isacharparenleft}{\kern0pt}{\isasymlambda}{\isacharunderscore}{\kern0pt}\ {\isacharunderscore}{\kern0pt}{\isachardot}{\kern0pt}\ {\isacharbrackleft}{\kern0pt}{\isacharbrackright}{\kern0pt}{\isacharparenright}{\kern0pt}{\isacharparenright}{\kern0pt}\ {\isasymemptyset}\ {\isacharparenleft}{\kern0pt}\isactrlbold A\ \isactrlbold {\isasymcdot}\ \isaconst{ofam}\ \isabound{x}{\isacharparenright}{\kern0pt}\ {\isasymand}\ {\isasymnot}\ \isaconst{prf{\isacharunderscore}{\kern0pt}derives{\isachardot}{\kern0pt}entails}\ {\isacharparenleft}{\kern0pt}\isaconst{sri{\isacharunderscore}{\kern0pt}host{\isachardot}{\kern0pt}sri{\isacharunderscore}{\kern0pt}derives}\ \isaconst{rku{\isacharunderscore}{\kern0pt}E}\ \isaconst{rku{\isacharunderscore}{\kern0pt}ar}\ \isaconst{rku{\isacharunderscore}{\kern0pt}ante}\ \isaconst{sri{\isacharunderscore}{\kern0pt}noX}\ {\isacharparenleft}{\kern0pt}{\isasymlambda}{\isacharunderscore}{\kern0pt}\ {\isacharunderscore}{\kern0pt}{\isachardot}{\kern0pt}\ {\isacharbrackleft}{\kern0pt}{\isacharbrackright}{\kern0pt}{\isacharparenright}{\kern0pt}{\isacharparenright}{\kern0pt}\ {\isasymemptyset}\ {\isacharparenleft}{\kern0pt}\isactrlbold {\isasymnot}\isactrlbold A\ \isactrlbold {\isasymcdot}\ \isaconst{ofam}\ \isabound{x}{\isacharparenright}{\kern0pt}}%
}%
\SNIP{Hybrids-Paper-Statements:thm:rku-no-biv-0}{%
\isakeywordONE{thm}\isamarkupfalse%
\ rku{\isacharunderscore}{\kern0pt}no{\isacharunderscore}{\kern0pt}biv%
\isanewline%
}%
\SNIP{Hybrids-Paper-Statements:thm:rku-no-biv-1}{%
\isa{{\isasymexists}\isabound{x}{\isachardot}{\kern0pt}\ \isabound{x}\ {\isasymin}\ {\isacharminus}{\kern0pt}\ \isaconst{diagK}\ {\isasymand}\ {\isasymnot}\ \isaconst{prf{\isacharunderscore}{\kern0pt}derives{\isachardot}{\kern0pt}entails}\ {\isacharparenleft}{\kern0pt}\isaconst{sri{\isacharunderscore}{\kern0pt}host{\isachardot}{\kern0pt}sri{\isacharunderscore}{\kern0pt}derives}\ \isaconst{rku{\isacharunderscore}{\kern0pt}E}\ \isaconst{rku{\isacharunderscore}{\kern0pt}ar}\ \isaconst{rku{\isacharunderscore}{\kern0pt}ante}\ \isaconst{sri{\isacharunderscore}{\kern0pt}noX}\ {\isacharparenleft}{\kern0pt}{\isasymlambda}{\isacharunderscore}{\kern0pt}\ {\isacharunderscore}{\kern0pt}{\isachardot}{\kern0pt}\ {\isacharbrackleft}{\kern0pt}{\isacharbrackright}{\kern0pt}{\isacharparenright}{\kern0pt}{\isacharparenright}{\kern0pt}\ {\isasymemptyset}\ {\isacharparenleft}{\kern0pt}\isactrlbold A\ \isactrlbold {\isasymcdot}\ \isaconst{ofam}\ \isabound{x}\ \isactrlbold B{\isacharparenright}{\kern0pt}}%
}%
\SNIP{Hybrids-Paper-Statements:thm:rku-ok-bad-0}{%
\isakeywordONE{thm}\isamarkupfalse%
\ rku{\isacharunderscore}{\kern0pt}ok{\isacharunderscore}{\kern0pt}bad%
\isanewline%
}%
\SNIP{Hybrids-Paper-Statements:thm:rku-ok-bad-1}{%
\isa{\isaconst{sri{\isacharunderscore}{\kern0pt}ok}\ {\isacharbraceleft}{\kern0pt}\isabound{k}{\isachardot}{\kern0pt}\ {\isadigit{1}}{\isadigit{0}}{\isadigit{0}}{\isadigit{0}}\ {\isasymle}\ \isabound{k}{\isacharbraceright}{\kern0pt}\ \isavar{P}\ {\isacharparenleft}{\kern0pt}\isactrlbold {\isadigit{0}}\ \isactrlbold {\isacharequal}{\kern0pt}\ \isactrlbold S\ \isactrlbold {\isadigit{0}}{\isacharparenright}{\kern0pt}}%
}%
\SNIP{Hybrids-Paper-Statements:thm:rku-ok-subf-0}{%
\isakeywordONE{thm}\isamarkupfalse%
\ rku{\isacharunderscore}{\kern0pt}ok{\isacharunderscore}{\kern0pt}subf%
\isanewline%
}%
\SNIP{Hybrids-Paper-Statements:thm:rku-ok-subf-1}{%
\isa{{\isasymlbrakk}\isaconst{sri{\isacharunderscore}{\kern0pt}ok}\ \isavar{E}\ \isavar{P}\ \isavar{t}{\isacharsemicolon}{\kern0pt}\ {\isasymAnd}\isabound{v}{\isachardot}{\kern0pt}\ \isaconst{sri{\isacharunderscore}{\kern0pt}ok}\ \isavar{E}\ \isavar{P}\ {\isacharparenleft}{\kern0pt}\isavar{f}\ \isabound{v}{\isacharparenright}{\kern0pt}{\isasymrbrakk}\ {\isasymLongrightarrow}\ \isaconst{sri{\isacharunderscore}{\kern0pt}ok}\ \isavar{E}\ \isavar{P}\ {\isacharparenleft}{\kern0pt}\isaconst{trm{\isacharunderscore}{\kern0pt}subf}\ \isavar{f}\ \isavar{t}{\isacharparenright}{\kern0pt}}%
}%
\SNIP{Hybrids-Paper-Statements:thm:rku-read-commute-0}{%
\isakeywordONE{thm}\isamarkupfalse%
\ rku{\isacharunderscore}{\kern0pt}read{\isacharunderscore}{\kern0pt}commute%
\isanewline%
}%
\SNIP{Hybrids-Paper-Statements:thm:rku-read-commute-1}{%
\isa{\isaconst{rku{\isacharunderscore}{\kern0pt}ren}\ \isaconst{rku{\isacharunderscore}{\kern0pt}rdk}\ {\isacharparenleft}{\kern0pt}\isaconst{rim{\isacharunderscore}{\kern0pt}hyp}\ \isaconst{grk{\isacharunderscore}{\kern0pt}imp}\ \isavar{D}\ \isaconst{gmsV}\ \isavar{es}\ \isavar{x}\ \isavar{x{\isacharprime}{\kern0pt}}\ \isavar{w}{\isacharparenright}{\kern0pt}\ {\isacharequal}{\kern0pt}\ \isaconst{rim{\isacharunderscore}{\kern0pt}hyp}\ \isaconst{rku{\isacharunderscore}{\kern0pt}impU}\ \isavar{D}\ \isaconst{gmsV}\ {\isacharparenleft}{\kern0pt}\isaconst{map}\ {\isacharparenleft}{\kern0pt}\isaconst{rku{\isacharunderscore}{\kern0pt}ren}\ \isaconst{rku{\isacharunderscore}{\kern0pt}rdk}{\isacharparenright}{\kern0pt}\ \isavar{es}{\isacharparenright}{\kern0pt}\ {\isacharparenleft}{\kern0pt}\isaconst{rku{\isacharunderscore}{\kern0pt}ren}\ \isaconst{rku{\isacharunderscore}{\kern0pt}rdk}\ \isavar{x}{\isacharparenright}{\kern0pt}\ {\isacharparenleft}{\kern0pt}\isaconst{rku{\isacharunderscore}{\kern0pt}ren}\ \isaconst{rku{\isacharunderscore}{\kern0pt}rdk}\ \isavar{x{\isacharprime}{\kern0pt}}{\isacharparenright}{\kern0pt}\ {\isacharparenleft}{\kern0pt}\isaconst{rku{\isacharunderscore}{\kern0pt}ren}\ \isaconst{rku{\isacharunderscore}{\kern0pt}rdk}\ \isavar{w}{\isacharparenright}{\kern0pt}}%
}%
\SNIP{Hybrids-Paper-Statements:thm:rku-wft-ofamA-0}{%
\isakeywordONE{thm}\isamarkupfalse%
\ rku{\isacharunderscore}{\kern0pt}wft{\isacharunderscore}{\kern0pt}ofamA%
\isanewline%
}%
\SNIP{Hybrids-Paper-Statements:thm:rku-wft-ofamA-1}{%
\isa{\isaconst{wft}\ {\isacharparenleft}{\kern0pt}\isactrlbold A\ \isactrlbold {\isasymcdot}\ \isaconst{ofam}\ \isavar{x}{\isacharparenright}{\kern0pt}\isasep\isanewline%
}%
\SNIP{Hybrids-Paper-Statements:thm:rku-wft-ofamA-2}{%
\isaconst{wft}\ {\isacharparenleft}{\kern0pt}\isactrlbold A\ \isactrlbold {\isasymcdot}\ \isaconst{ofam}\ \isavar{x}\ \isactrlbold B{\isacharparenright}{\kern0pt}\isasep\isanewline%
}%
\SNIP{Hybrids-Paper-Statements:thm:rku-wft-ofamA-3}{%
\isaconst{wft}\ {\isacharparenleft}{\kern0pt}\isactrlbold {\isasymnot}\isactrlbold A\ \isactrlbold {\isasymcdot}\ \isaconst{ofam}\ \isavar{x}{\isacharparenright}{\kern0pt}}%
}%
\SNIP{Hybrids-Paper-Statements:thm:rsx-H-val-0}{%
\isakeywordONE{thm}\isamarkupfalse%
\ rsx{\isacharunderscore}{\kern0pt}H{\isacharunderscore}{\kern0pt}val%
\isanewline%
}%
\SNIP{Hybrids-Paper-Statements:thm:rsx-H-val-1}{%
\isa{{\isasymexists}\isabound{s}{\isachardot}{\kern0pt}\ \isaconst{osr}\ \isabound{s}\ {\isacharparenleft}{\kern0pt}\isaconst{rsxH}\ \isavar{x}\ \isactrlbold {\isasymcdot}\ {\isacharparenleft}{\kern0pt}\isactrlbold n\isavar{k}{\isacharparenright}{\kern0pt}{\isacharparenright}{\kern0pt}\ {\isacharparenleft}{\kern0pt}\isaconst{sfApp}\ {\isasymlangle}\isavar{x}{\isacharcomma}{\kern0pt}\isavar{x}{\isasymrangle}\ \isavar{k}{\isacharparenright}{\kern0pt}}%
}%
\SNIP{Hybrids-Paper-Statements:thm:rsx-app-0}{%
\isakeywordONE{thm}\isamarkupfalse%
\ rsx{\isacharunderscore}{\kern0pt}app%
\isanewline%
}%
\SNIP{Hybrids-Paper-Statements:thm:rsx-app-1}{%
\isa{\isaconst{osr}\ \isavar{s}\ {\isacharparenleft}{\kern0pt}\isaconst{bsub}\ {\isacharparenleft}{\kern0pt}\isactrlbold n\isavar{k}{\isacharparenright}{\kern0pt}\ {\isacharparenleft}{\kern0pt}\isaconst{rsxC}\ \isavar{x}{\isacharparenright}{\kern0pt}{\isacharparenright}{\kern0pt}\ \isavar{r}\ {\isasymLongrightarrow}\ \isaconst{osr}\ {\isacharparenleft}{\kern0pt}\isaconst{Suc}\ {\isacharparenleft}{\kern0pt}\isaconst{Suc}\ {\isacharparenleft}{\kern0pt}\isaconst{Suc}\ \isavar{s}{\isacharparenright}{\kern0pt}{\isacharparenright}{\kern0pt}{\isacharparenright}{\kern0pt}\ {\isacharparenleft}{\kern0pt}\isaconst{rsxW}\ \isavar{x}\ \isactrlbold {\isasymcdot}\ \isaconst{rsxW}\ \isavar{x}\ \isactrlbold {\isasymcdot}\ {\isacharparenleft}{\kern0pt}\isactrlbold n\isavar{k}{\isacharparenright}{\kern0pt}{\isacharparenright}{\kern0pt}\ \isavar{r}}%
}%
\SNIP{Hybrids-Paper-Statements:thm:rsx-closed-T-0}{%
\isakeywordONE{thm}\isamarkupfalse%
\ rsx{\isacharunderscore}{\kern0pt}closed{\isacharunderscore}{\kern0pt}T%
\isanewline%
}%
\SNIP{Hybrids-Paper-Statements:thm:rsx-closed-T-1}{%
\isa{\isaconst{Syntax{\isacharunderscore}{\kern0pt}Term{\isachardot}{\kern0pt}closed}\ {\isacharparenleft}{\kern0pt}\isaconst{rsxT}\ \isavar{x}{\isacharparenright}{\kern0pt}}%
}%
\SNIP{Hybrids-Paper-Statements:thm:rsx-eq-val-0}{%
\isakeywordONE{thm}\isamarkupfalse%
\ rsx{\isacharunderscore}{\kern0pt}eq{\isacharunderscore}{\kern0pt}val%
\isanewline%
}%
\SNIP{Hybrids-Paper-Statements:thm:rsx-eq-val-1}{%
\isa{{\isasymexists}\isabound{s}{\isachardot}{\kern0pt}\ \isaconst{osr}\ \isabound{s}\ {\isacharparenleft}{\kern0pt}\isaconst{rsxH}\ \isavar{x}\ \isactrlbold {\isasymcdot}\ {\isacharparenleft}{\kern0pt}\isactrlbold n\isavar{k}{\isacharparenright}{\kern0pt}\ \isactrlbold {\isacharequal}{\kern0pt}\ \isactrlbold n\isavar{j}{\isacharparenright}{\kern0pt}\ {\isasymlbrace}\isaconst{sfApp}\ {\isasymlangle}\isavar{x}{\isacharcomma}{\kern0pt}\isavar{x}{\isasymrangle}\ \isavar{k}\ {\isacharequal}{\kern0pt}\ \isavar{j}{\isasymrbrace}}%
}%
\SNIP{Hybrids-Paper-Statements:thm:rsx-false-0}{%
\isakeywordONE{thm}\isamarkupfalse%
\ rsx{\isacharunderscore}{\kern0pt}false%
\isanewline%
}%
\SNIP{Hybrids-Paper-Statements:thm:rsx-false-1}{%
\isa{{\isasymlbrakk}{\isasymforall}\isabound{j}{\isachardot}{\kern0pt}\ \isaconst{sfApp}\ {\isasymlangle}\isavar{x}{\isacharcomma}{\kern0pt}\isavar{x}{\isasymrangle}\ \isabound{j}\ {\isasymnoteq}\ \isaconst{Suc}\ {\isadigit{0}}{\isacharsemicolon}{\kern0pt}\ \isaconst{sfApp}\ {\isasymlangle}\isavar{x}{\isacharcomma}{\kern0pt}\isavar{x}{\isasymrangle}\ {\isacharparenleft}{\kern0pt}\isavar{k}\ {\isacharplus}{\kern0pt}\ \isavar{d}{\isacharparenright}{\kern0pt}\ {\isacharequal}{\kern0pt}\ \isaconst{Suc}\ {\isacharparenleft}{\kern0pt}\isaconst{Suc}\ {\isadigit{0}}{\isacharparenright}{\kern0pt}{\isasymrbrakk}\ {\isasymLongrightarrow}\ {\isasymexists}\isabound{s}{\isachardot}{\kern0pt}\ \isaconst{osr}\ \isabound{s}\ {\isacharparenleft}{\kern0pt}\isaconst{rsxW}\ \isavar{x}\ \isactrlbold {\isasymcdot}\ \isaconst{rsxW}\ \isavar{x}\ \isactrlbold {\isasymcdot}\ {\isacharparenleft}{\kern0pt}\isactrlbold n\isavar{k}{\isacharparenright}{\kern0pt}{\isacharparenright}{\kern0pt}\ {\isasymlbrace}\isaconst{False}{\isasymrbrace}}%
}%
\SNIP{Hybrids-Paper-Statements:thm:rsx-hev-WW-0}{%
\isakeywordONE{thm}\isamarkupfalse%
\ rsx{\isacharunderscore}{\kern0pt}hev{\isacharunderscore}{\kern0pt}WW%
\isanewline%
}%
\SNIP{Hybrids-Paper-Statements:thm:rsx-hev-WW-1}{%
\isa{\isaconst{hev}\ {\isacharparenleft}{\kern0pt}\isaconst{Suc}\ {\isacharparenleft}{\kern0pt}\isaconst{Suc}\ \isavar{s}{\isacharparenright}{\kern0pt}{\isacharparenright}{\kern0pt}\ {\isacharparenleft}{\kern0pt}\isaconst{rsxW}\ \isavar{x}\ \isactrlbold {\isasymcdot}\ \isaconst{rsxW}\ \isavar{x}{\isacharparenright}{\kern0pt}\ {\isacharparenleft}{\kern0pt}\isaconst{rhLam}\ {\isacharparenleft}{\kern0pt}\isaconst{rsxC}\ \isavar{x}{\isacharparenright}{\kern0pt}{\isacharparenright}{\kern0pt}}%
}%
\SNIP{Hybrids-Paper-Statements:thm:rsx-true-0}{%
\isakeywordONE{thm}\isamarkupfalse%
\ rsx{\isacharunderscore}{\kern0pt}true%
\isanewline%
}%
\SNIP{Hybrids-Paper-Statements:thm:rsx-true-1}{%
\isa{{\isasymlbrakk}{\isasymforall}\isabound{j}{\isachardot}{\kern0pt}\ \isaconst{sfApp}\ {\isasymlangle}\isavar{x}{\isacharcomma}{\kern0pt}\isavar{x}{\isasymrangle}\ \isabound{j}\ {\isasymnoteq}\ \isaconst{Suc}\ {\isacharparenleft}{\kern0pt}\isaconst{Suc}\ {\isadigit{0}}{\isacharparenright}{\kern0pt}{\isacharsemicolon}{\kern0pt}\ \isaconst{sfApp}\ {\isasymlangle}\isavar{x}{\isacharcomma}{\kern0pt}\isavar{x}{\isasymrangle}\ {\isacharparenleft}{\kern0pt}\isavar{k}\ {\isacharplus}{\kern0pt}\ \isavar{d}{\isacharparenright}{\kern0pt}\ {\isacharequal}{\kern0pt}\ \isaconst{Suc}\ {\isadigit{0}}{\isasymrbrakk}\ {\isasymLongrightarrow}\ {\isasymexists}\isabound{s}{\isachardot}{\kern0pt}\ \isaconst{osr}\ \isabound{s}\ {\isacharparenleft}{\kern0pt}\isaconst{rsxW}\ \isavar{x}\ \isactrlbold {\isasymcdot}\ \isaconst{rsxW}\ \isavar{x}\ \isactrlbold {\isasymcdot}\ {\isacharparenleft}{\kern0pt}\isactrlbold n\isavar{k}{\isacharparenright}{\kern0pt}{\isacharparenright}{\kern0pt}\ {\isasymlbrace}\isaconst{True}{\isasymrbrace}}%
}%
\SNIP{Hybrids-Paper-Statements:thm:rsx-wft-T-0}{%
\isakeywordONE{thm}\isamarkupfalse%
\ rsx{\isacharunderscore}{\kern0pt}wft{\isacharunderscore}{\kern0pt}T%
\isanewline%
}%
\SNIP{Hybrids-Paper-Statements:thm:rsx-wft-T-1}{%
\isa{\isaconst{wft}\ {\isacharparenleft}{\kern0pt}\isaconst{rsxT}\ \isavar{x}{\isacharparenright}{\kern0pt}}%
}%
\SNIP{Hybrids-Paper-Statements:thm:sri-bad-lv-fails-0}{%
\isakeywordONE{thm}\isamarkupfalse%
\ sri{\isacharunderscore}{\kern0pt}bad{\isacharunderscore}{\kern0pt}lv{\isacharunderscore}{\kern0pt}fails%
\isanewline%
}%
\SNIP{Hybrids-Paper-Statements:thm:sri-bad-lv-fails-1}{%
\isa{\isaconst{sri{\isacharunderscore}{\kern0pt}ok}\ {\isacharbraceleft}{\kern0pt}{\isadigit{1}}{\isadigit{0}}{\isacharbraceright}{\kern0pt}\ {\isacharparenleft}{\kern0pt}{\isasymlambda}\isabound{j}{\isachardot}{\kern0pt}\ \isavar{lv}\ \isabound{j}\ {\isacharless}{\kern0pt}\ \isavar{lv}\ {\isadigit{1}}{\isadigit{0}}{\isacharparenright}{\kern0pt}\ \isactrlbold {\isadigit{0}}\ {\isasymand}\ {\isasymnot}\ \isaconst{sri{\isacharunderscore}{\kern0pt}ok}\ {\isacharbraceleft}{\kern0pt}{\isadigit{1}}{\isadigit{0}}{\isacharbraceright}{\kern0pt}\ {\isacharparenleft}{\kern0pt}{\isasymlambda}\isabound{j}{\isachardot}{\kern0pt}\ \isavar{lv}\ \isabound{j}\ {\isacharless}{\kern0pt}\ \isavar{lv}\ {\isadigit{1}}{\isadigit{0}}{\isacharparenright}{\kern0pt}\ {\isacharparenleft}{\kern0pt}\isaconst{sri{\isacharunderscore}{\kern0pt}bad{\isacharunderscore}{\kern0pt}ante}\ {\isadigit{1}}{\isadigit{0}}\ {\isacharbrackleft}{\kern0pt}\isactrlbold {\isadigit{0}}{\isacharbrackright}{\kern0pt}{\isacharparenright}{\kern0pt}}%
}%
\SNIP{Hybrids-Paper-Statements:thm:sri-bad-not-gd-num-0}{%
\isakeywordONE{thm}\isamarkupfalse%
\ sri{\isacharunderscore}{\kern0pt}bad{\isacharunderscore}{\kern0pt}not{\isacharunderscore}{\kern0pt}gd{\isacharunderscore}{\kern0pt}num%
\isanewline%
}%
\SNIP{Hybrids-Paper-Statements:thm:sri-bad-not-gd-num-1}{%
\isa{{\isasymnot}\ \isaconst{sri{\isacharunderscore}{\kern0pt}gd}\ \isaconst{sri{\isacharunderscore}{\kern0pt}nlt}\ \isaconst{sri{\isacharunderscore}{\kern0pt}nR}\ {\isacharbraceleft}{\kern0pt}{\isadigit{1}}{\isadigit{0}}{\isacharbraceright}{\kern0pt}\ \isavar{rk}\ {\isacharparenleft}{\kern0pt}{\isasymlambda}{\isacharunderscore}{\kern0pt}{\isachardot}{\kern0pt}\ {\isadigit{1}}{\isacharparenright}{\kern0pt}\ {\isacharparenleft}{\kern0pt}\isavar{rk}\ {\isadigit{1}}{\isadigit{0}}{\isacharparenright}{\kern0pt}\ \isavar{n}\ {\isacharbraceleft}{\kern0pt}{\isacharbraceright}{\kern0pt}\ {\isacharbraceleft}{\kern0pt}{\isacharbraceright}{\kern0pt}\ {\isacharparenleft}{\kern0pt}\isaconst{sri{\isacharunderscore}{\kern0pt}bad{\isacharunderscore}{\kern0pt}ante}\ {\isadigit{1}}{\isadigit{0}}\ {\isacharbrackleft}{\kern0pt}\isactrlbold n\isavar{n}{\isacharbrackright}{\kern0pt}{\isacharparenright}{\kern0pt}}%
}%
\SNIP{Hybrids-Paper-Statements:thm:sri-gcalc-sig-strip-noX-0}{%
\isakeywordONE{thm}\isamarkupfalse%
\ sri{\isacharunderscore}{\kern0pt}gcalc{\isacharunderscore}{\kern0pt}sig{\isacharunderscore}{\kern0pt}strip{\isacharunderscore}{\kern0pt}noX%
\isanewline%
}%
\SNIP{Hybrids-Paper-Statements:thm:sri-gcalc-sig-strip-noX-1}{%
\isa{\isaconst{sri{\isacharunderscore}{\kern0pt}tab}\ \isavar{slt}\ \isavar{sR}\ \isavar{E}\ \isavar{ar}\ \isavar{lv}\ \isavar{ante}\ {\isasymLongrightarrow}\ \isaconst{gcalc{\isacharunderscore}{\kern0pt}sig{\isacharunderscore}{\kern0pt}strip}\ {\isacharparenleft}{\kern0pt}\isaconst{wftx}\ \isavar{E}{\isacharparenright}{\kern0pt}\ {\isacharparenleft}{\kern0pt}\isaconst{hstepx}\ \isavar{E}{\isacharparenright}{\kern0pt}\ {\isacharparenleft}{\kern0pt}\isaconst{prf{\isacharunderscore}{\kern0pt}derives{\isachardot}{\kern0pt}entails}\ {\isacharparenleft}{\kern0pt}\isaconst{sri{\isacharunderscore}{\kern0pt}host{\isachardot}{\kern0pt}sri{\isacharunderscore}{\kern0pt}derives}\ \isavar{E}\ \isavar{ar}\ \isavar{ante}\ \isaconst{sri{\isacharunderscore}{\kern0pt}noX}\ \isavar{bnd}{\isacharparenright}{\kern0pt}{\isacharparenright}{\kern0pt}}%
}%
\SNIP{Hybrids-Paper-Statements:thm:sri-gd-app-inv-0}{%
\isakeywordONE{thm}\isamarkupfalse%
\ sri{\isacharunderscore}{\kern0pt}gd{\isacharunderscore}{\kern0pt}app{\isacharunderscore}{\kern0pt}inv%
\isanewline%
}%
\SNIP{Hybrids-Paper-Statements:thm:sri-gd-app-inv-1}{%
\isa{\isaconst{sri{\isacharunderscore}{\kern0pt}gd}\ \isavar{slt}\ \isavar{sR}\ \isavar{E}\ \isavar{rk}\ \isavar{ar}\ \isavar{r{\isadigit{0}}{\isachardot}{\kern0pt}{\isadigit{0}}}\ \isavar{{\isasymbeta}}\ \isavar{N}\ \isavar{M}\ {\isacharparenleft}{\kern0pt}\isavar{t}\ \isactrlbold {\isasymcdot}\ \isavar{u}{\isacharparenright}{\kern0pt}\ {\isasymLongrightarrow}\ \isaconst{sri{\isacharunderscore}{\kern0pt}gd}\ \isavar{slt}\ \isavar{sR}\ \isavar{E}\ \isavar{rk}\ \isavar{ar}\ \isavar{r{\isadigit{0}}{\isachardot}{\kern0pt}{\isadigit{0}}}\ \isavar{{\isasymbeta}}\ \isavar{N}\ \isavar{M}\ \isavar{t}\ {\isasymand}\ \isaconst{sri{\isacharunderscore}{\kern0pt}gd}\ \isavar{slt}\ \isavar{sR}\ \isavar{E}\ \isavar{rk}\ \isavar{ar}\ \isavar{r{\isadigit{0}}{\isachardot}{\kern0pt}{\isadigit{0}}}\ \isavar{{\isasymbeta}}\ \isavar{N}\ \isavar{M}\ \isavar{u}\ {\isasymor}\ \isavar{t}\ {\isacharequal}{\kern0pt}\ \isactrlbold A\ {\isasymand}\ {\isacharparenleft}{\kern0pt}{\isasymexists}\isabound{b}{\isachardot}{\kern0pt}\ \isavar{u}\ {\isacharequal}{\kern0pt}\ \isactrlbold {\isasymlambda}\isabound{b}\ {\isasymand}\ \isaconst{sri{\isacharunderscore}{\kern0pt}gd}\ \isavar{slt}\ \isavar{sR}\ \isavar{E}\ \isavar{rk}\ \isavar{ar}\ \isavar{r{\isadigit{0}}{\isachardot}{\kern0pt}{\isadigit{0}}}\ \isavar{{\isasymbeta}}\ {\isacharparenleft}{\kern0pt}\isaconst{insert}\ {\isadigit{0}}\ {\isacharparenleft}{\kern0pt}\isaconst{Suc}\ {\isacharbackquote}{\kern0pt}\ \isavar{N}{\isacharparenright}{\kern0pt}{\isacharparenright}{\kern0pt}\ {\isacharparenleft}{\kern0pt}\isaconst{Suc}\ {\isacharbackquote}{\kern0pt}\ \isavar{M}{\isacharparenright}{\kern0pt}\ \isabound{b}{\isacharparenright}{\kern0pt}\ {\isasymor}\ {\isacharparenleft}{\kern0pt}{\isasymexists}\isabound{b}\ \isabound{k}{\isachardot}{\kern0pt}\ \isavar{t}\ {\isacharequal}{\kern0pt}\ \isactrlbold {\isasymlambda}\isabound{b}\ {\isasymand}\ \isavar{u}\ {\isacharequal}{\kern0pt}\ \isactrlbold n\isabound{k}\ {\isasymand}\ \isaconst{sri{\isacharunderscore}{\kern0pt}gd}\ \isavar{slt}\ \isavar{sR}\ \isavar{E}\ \isavar{rk}\ \isavar{ar}\ \isavar{r{\isadigit{0}}{\isachardot}{\kern0pt}{\isadigit{0}}}\ \isavar{{\isasymbeta}}\ {\isacharparenleft}{\kern0pt}\isaconst{insert}\ {\isadigit{0}}\ {\isacharparenleft}{\kern0pt}\isaconst{Suc}\ {\isacharbackquote}{\kern0pt}\ \isavar{N}{\isacharparenright}{\kern0pt}{\isacharparenright}{\kern0pt}\ {\isacharparenleft}{\kern0pt}\isaconst{Suc}\ {\isacharbackquote}{\kern0pt}\ \isavar{M}{\isacharparenright}{\kern0pt}\ \isabound{b}{\isacharparenright}{\kern0pt}\ {\isasymor}\ {\isacharparenleft}{\kern0pt}{\isasymexists}\isabound{j}{\isachardot}{\kern0pt}\ \isavar{t}\ {\isacharequal}{\kern0pt}\ \isaconst{trmOpr}\ \isabound{j}\ {\isadigit{0}}\ {\isacharbrackleft}{\kern0pt}{\isacharbrackright}{\kern0pt}\ {\isasymand}\ \isabound{j}\ {\isasymin}\ \isavar{E}\ {\isasymand}\ \isavar{rk}\ \isabound{j}\ {\isacharequal}{\kern0pt}\ \isavar{r{\isadigit{0}}{\isachardot}{\kern0pt}{\isadigit{0}}}\ {\isasymand}\ {\isadigit{0}}\ {\isacharless}{\kern0pt}\ \isavar{ar}\ \isabound{j}\ {\isasymand}\ \isaconst{sri{\isacharunderscore}{\kern0pt}low}\ {\isacharparenleft}{\kern0pt}\isavar{slt}\ \isavar{r{\isadigit{0}}{\isachardot}{\kern0pt}{\isadigit{0}}}{\isacharparenright}{\kern0pt}\ \isavar{{\isasymbeta}}\ \isavar{M}\ \isavar{u}{\isacharparenright}{\kern0pt}}%
}%
\SNIP{Hybrids-Paper-Statements:thm:sri-gd-mono-0}{%
\isakeywordONE{thm}\isamarkupfalse%
\ sri{\isacharunderscore}{\kern0pt}gd{\isacharunderscore}{\kern0pt}mono%
\isanewline%
}%
\SNIP{Hybrids-Paper-Statements:thm:sri-gd-mono-1}{%
\isa{{\isasymlbrakk}\isaconst{sri{\isacharunderscore}{\kern0pt}gd}\ \isavar{slt}\ \isavar{sR}\ \isavar{E}\ \isavar{rk}\ \isavar{ar}\ \isavar{r{\isadigit{0}}{\isachardot}{\kern0pt}{\isadigit{0}}}\ \isavar{{\isasymbeta}}\ \isavar{N}\ \isavar{M}\ \isavar{t}{\isacharsemicolon}{\kern0pt}\ \isavar{N}\ {\isasymsubseteq}\ \isavar{N{\isacharprime}{\kern0pt}}{\isacharsemicolon}{\kern0pt}\ \isavar{M}\ {\isasymsubseteq}\ \isavar{M{\isacharprime}{\kern0pt}}{\isasymrbrakk}\ {\isasymLongrightarrow}\ \isaconst{sri{\isacharunderscore}{\kern0pt}gd}\ \isavar{slt}\ \isavar{sR}\ \isavar{E}\ \isavar{rk}\ \isavar{ar}\ \isavar{r{\isadigit{0}}{\isachardot}{\kern0pt}{\isadigit{0}}}\ \isavar{{\isasymbeta}}\ \isavar{N{\isacharprime}{\kern0pt}}\ \isavar{M{\isacharprime}{\kern0pt}}\ \isavar{t}}%
}%
\SNIP{Hybrids-Paper-Statements:thm:sri-gd-ok-0}{%
\isakeywordONE{thm}\isamarkupfalse%
\ sri{\isacharunderscore}{\kern0pt}gd{\isacharunderscore}{\kern0pt}ok%
\isanewline%
}%
\SNIP{Hybrids-Paper-Statements:thm:sri-gd-ok-1}{%
\isa{\isaconst{sri{\isacharunderscore}{\kern0pt}ok}\ \isavar{E}\ {\isacharparenleft}{\kern0pt}{\isasymlambda}\isabound{j}{\isachardot}{\kern0pt}\ \isavar{rk}\ \isabound{j}\ {\isacharless}{\kern0pt}\ \isavar{r{\isadigit{0}}{\isachardot}{\kern0pt}{\isadigit{0}}}{\isacharparenright}{\kern0pt}\ \isavar{t}\ {\isasymLongrightarrow}\ \isaconst{sri{\isacharunderscore}{\kern0pt}gd}\ \isavar{slt}\ \isavar{sR}\ \isavar{E}\ \isavar{rk}\ \isavar{ar}\ \isavar{r{\isadigit{0}}{\isachardot}{\kern0pt}{\isadigit{0}}}\ \isavar{{\isasymbeta}}\ \isavar{N}\ \isavar{M}\ \isavar{t}}%
}%
\SNIP{Hybrids-Paper-Statements:thm:sri-host-scanI-0}{%
\isakeywordONE{thm}\isamarkupfalse%
\ sri{\isacharunderscore}{\kern0pt}host{\isacharunderscore}{\kern0pt}scanI%
\isanewline%
}%
\SNIP{Hybrids-Paper-Statements:thm:sri-host-scanI-1}{%
\isa{{\isasymlbrakk}\isaconst{sri{\isacharunderscore}{\kern0pt}ord}\ \isavar{sR}{\isacharsemicolon}{\kern0pt}\ {\isasymAnd}\isabound{k}{\isachardot}{\kern0pt}\ \isabound{k}\ {\isasymin}\ \isavar{E}\ {\isasymLongrightarrow}\ {\isadigit{1}}{\isadigit{0}}\ {\isasymle}\ \isabound{k}{\isacharsemicolon}{\kern0pt}\ {\isasymAnd}\isabound{k}\ \isabound{ts}\ \isabound{{\isasymsigma}}{\isachardot}{\kern0pt}\ {\isasymlbrakk}\isabound{k}\ {\isasymin}\ \isavar{E}{\isacharsemicolon}{\kern0pt}\ \isaconst{length}\ \isabound{ts}\ {\isacharequal}{\kern0pt}\ \isavar{ar}\ \isabound{k}{\isasymrbrakk}\ {\isasymLongrightarrow}\ \isabound{{\isasymsigma}}\ {\isasymdownharpoonleft}\ \isavar{ante}\ \isabound{k}\ \isabound{ts}\ {\isacharequal}{\kern0pt}\ \isavar{ante}\ \isabound{k}\ {\isacharparenleft}{\kern0pt}\isaconst{map}\ {\isacharparenleft}{\kern0pt}{\isacharparenleft}{\kern0pt}{\isasymdownharpoonleft}{\isacharparenright}{\kern0pt}\ \isabound{{\isasymsigma}}{\isacharparenright}{\kern0pt}\ \isabound{ts}{\isacharparenright}{\kern0pt}{\isacharsemicolon}{\kern0pt}\ {\isasymAnd}\isabound{k}\ \isabound{ts}{\isachardot}{\kern0pt}\ {\isasymlbrakk}\isabound{k}\ {\isasymin}\ \isavar{E}{\isacharsemicolon}{\kern0pt}\ \isaconst{length}\ \isabound{ts}\ {\isacharequal}{\kern0pt}\ \isavar{ar}\ \isabound{k}{\isacharsemicolon}{\kern0pt}\ {\isasymforall}\isabound{t}{\isasymin}\isaconst{set}\ \isabound{ts}{\isachardot}{\kern0pt}\ \isaconst{wftx}\ \isavar{E}\ \isabound{t}{\isasymrbrakk}\ {\isasymLongrightarrow}\ \isaconst{wftx}\ \isavar{E}\ {\isacharparenleft}{\kern0pt}\isavar{ante}\ \isabound{k}\ \isabound{ts}{\isacharparenright}{\kern0pt}{\isacharsemicolon}{\kern0pt}\ {\isasymAnd}\isabound{k}\ \isabound{ts}{\isachardot}{\kern0pt}\ {\isasymlbrakk}\isabound{k}\ {\isasymin}\ \isavar{E}{\isacharsemicolon}{\kern0pt}\ \isaconst{length}\ \isabound{ts}\ {\isacharequal}{\kern0pt}\ \isavar{ar}\ \isabound{k}{\isacharsemicolon}{\kern0pt}\ {\isasymforall}\isabound{t}{\isasymin}\isaconst{set}\ \isabound{ts}{\isachardot}{\kern0pt}\ \isaconst{sri{\isacharunderscore}{\kern0pt}ok}\ \isavar{E}\ {\isacharparenleft}{\kern0pt}{\isasymlambda}\isabound{j}{\isachardot}{\kern0pt}\ \isavar{lv}\ \isabound{j}\ {\isacharless}{\kern0pt}\ \isavar{lv}\ \isabound{k}{\isacharparenright}{\kern0pt}\ \isabound{t}{\isasymrbrakk}\ {\isasymLongrightarrow}\ \isaconst{sri{\isacharunderscore}{\kern0pt}ok}\ \isavar{E}\ {\isacharparenleft}{\kern0pt}{\isasymlambda}\isabound{j}{\isachardot}{\kern0pt}\ \isavar{lv}\ \isabound{j}\ {\isacharless}{\kern0pt}\ \isavar{lv}\ \isabound{k}{\isacharparenright}{\kern0pt}\ {\isacharparenleft}{\kern0pt}\isavar{ante}\ \isabound{k}\ \isabound{ts}{\isacharparenright}{\kern0pt}{\isacharsemicolon}{\kern0pt}\ {\isasymAnd}\isabound{P}\ \isabound{P{\isacharprime}{\kern0pt}}\ \isabound{{\isasymGamma}}\ \isabound{c}{\isachardot}{\kern0pt}\ {\isasymlbrakk}\isaconst{set}\ \isabound{P}\ {\isasymsubseteq}\ \isaconst{set}\ \isabound{P{\isacharprime}{\kern0pt}}{\isacharsemicolon}{\kern0pt}\ \isavar{X}\ \isabound{P}\ \isabound{{\isasymGamma}}\ \isabound{c}{\isasymrbrakk}\ {\isasymLongrightarrow}\ \isavar{X}\ \isabound{P{\isacharprime}{\kern0pt}}\ \isabound{{\isasymGamma}}\ \isabound{c}{\isacharsemicolon}{\kern0pt}\ {\isasymAnd}\isabound{P}\ \isabound{{\isasymGamma}}\ \isabound{c}{\isachardot}{\kern0pt}\ {\isasymlbrakk}{\isasymAnd}\isabound{{\isasymGamma}{\isacharprime}{\kern0pt}}\ \isabound{c{\isacharprime}{\kern0pt}}{\isachardot}{\kern0pt}\ \isabound{P}\ {\isasymC}{\isasymlbrakk}\isabound{{\isasymGamma}{\isacharprime}{\kern0pt}}\ {\isasymturnstile}\ \isabound{c{\isacharprime}{\kern0pt}}{\isasymrbrakk}\ {\isasymLongrightarrow}\ \isaconst{wftx}\ \isavar{E}\ \isabound{c{\isacharprime}{\kern0pt}}{\isacharsemicolon}{\kern0pt}\ \isavar{X}\ \isabound{P}\ \isabound{{\isasymGamma}}\ \isabound{c}{\isasymrbrakk}\ {\isasymLongrightarrow}\ \isaconst{wftx}\ \isavar{E}\ \isabound{c}{\isasymrbrakk}\ {\isasymLongrightarrow}\ \isaconst{sri{\isacharunderscore}{\kern0pt}host}\ \isavar{slt}\ \isavar{sR}\ \isavar{E}\ \isavar{ar}\ \isavar{lv}\ \isavar{ante}\ \isavar{X}}%
}%
\SNIP{Hybrids-Paper-Statements:thm:sri-ok-wftI-0}{%
\isakeywordONE{thm}\isamarkupfalse%
\ sri{\isacharunderscore}{\kern0pt}ok{\isacharunderscore}{\kern0pt}wftI%
\isanewline%
}%
\SNIP{Hybrids-Paper-Statements:thm:sri-ok-wftI-1}{%
\isa{{\isasymlbrakk}{\isasymAnd}\isabound{k}{\isachardot}{\kern0pt}\ \isabound{k}\ {\isasymin}\ \isavar{E}\ {\isasymLongrightarrow}\ {\isadigit{1}}{\isadigit{0}}\ {\isasymle}\ \isabound{k}{\isacharsemicolon}{\kern0pt}\ \isaconst{wft}\ \isavar{t}{\isasymrbrakk}\ {\isasymLongrightarrow}\ \isaconst{sri{\isacharunderscore}{\kern0pt}ok}\ \isavar{E}\ \isavar{P}\ \isavar{t}}%
}%
\SNIP{Hybrids-Paper-Statements:thm:sri-tab-tiny-0}{%
\isakeywordONE{thm}\isamarkupfalse%
\ sri{\isacharunderscore}{\kern0pt}tab{\isacharunderscore}{\kern0pt}tiny%
\isanewline%
}%
\SNIP{Hybrids-Paper-Statements:thm:sri-tab-tiny-1}{%
\isa{\isaconst{sri{\isacharunderscore}{\kern0pt}tab}\ \isaconst{sri{\isacharunderscore}{\kern0pt}nlt}\ \isaconst{sri{\isacharunderscore}{\kern0pt}nR}\ {\isacharbraceleft}{\kern0pt}{\isadigit{1}}{\isadigit{0}}{\isacharbraceright}{\kern0pt}\ {\isacharparenleft}{\kern0pt}{\isasymlambda}{\isacharunderscore}{\kern0pt}{\isachardot}{\kern0pt}\ {\isadigit{1}}{\isacharparenright}{\kern0pt}\ {\isacharparenleft}{\kern0pt}{\isasymlambda}{\isacharunderscore}{\kern0pt}{\isachardot}{\kern0pt}\ {\isadigit{0}}{\isacharparenright}{\kern0pt}\ \isaconst{sri{\isacharunderscore}{\kern0pt}tiny{\isacharunderscore}{\kern0pt}ante}}%
}%
\SNIP{Hybrids-Paper-Statements:thm:sri-tiny-bad-not-derivable-0}{%
\isakeywordONE{thm}\isamarkupfalse%
\ sri{\isacharunderscore}{\kern0pt}tiny{\isacharunderscore}{\kern0pt}bad{\isacharunderscore}{\kern0pt}not{\isacharunderscore}{\kern0pt}derivable%
\isanewline%
}%
\SNIP{Hybrids-Paper-Statements:thm:sri-tiny-bad-not-derivable-1}{%
\isa{{\isasymnot}\ \isaconst{prf{\isacharunderscore}{\kern0pt}derives{\isachardot}{\kern0pt}entails}\ {\isacharparenleft}{\kern0pt}\isaconst{sri{\isacharunderscore}{\kern0pt}host{\isachardot}{\kern0pt}sri{\isacharunderscore}{\kern0pt}derives}\ {\isacharbraceleft}{\kern0pt}{\isadigit{1}}{\isadigit{0}}{\isacharbraceright}{\kern0pt}\ {\isacharparenleft}{\kern0pt}{\isasymlambda}{\isacharunderscore}{\kern0pt}{\isachardot}{\kern0pt}\ {\isadigit{1}}{\isacharparenright}{\kern0pt}\ \isaconst{sri{\isacharunderscore}{\kern0pt}tiny{\isacharunderscore}{\kern0pt}ante}\ \isaconst{sri{\isacharunderscore}{\kern0pt}noX}\ {\isacharparenleft}{\kern0pt}{\isasymlambda}{\isacharunderscore}{\kern0pt}\ {\isacharunderscore}{\kern0pt}{\isachardot}{\kern0pt}\ {\isacharbrackleft}{\kern0pt}{\isacharbrackright}{\kern0pt}{\isacharparenright}{\kern0pt}{\isacharparenright}{\kern0pt}\ {\isacharbraceleft}{\kern0pt}{\isacharbar}{\kern0pt}{\isacharbar}{\kern0pt}{\isacharbraceright}{\kern0pt}\ \isaconst{sri{\isacharunderscore}{\kern0pt}tiny{\isacharunderscore}{\kern0pt}bad}}%
}%
\SNIP{Hybrids-Paper-Statements:thm:sri-tiny-true-iff-0}{%
\isakeywordONE{thm}\isamarkupfalse%
\ sri{\isacharunderscore}{\kern0pt}tiny{\isacharunderscore}{\kern0pt}true{\isacharunderscore}{\kern0pt}iff%
\isanewline%
}%
\SNIP{Hybrids-Paper-Statements:thm:sri-tiny-true-iff-1}{%
\isa{\isaconst{prf{\isacharunderscore}{\kern0pt}derives{\isachardot}{\kern0pt}entails}\ {\isacharparenleft}{\kern0pt}\isaconst{sri{\isacharunderscore}{\kern0pt}host{\isachardot}{\kern0pt}sri{\isacharunderscore}{\kern0pt}derives}\ {\isacharbraceleft}{\kern0pt}{\isadigit{1}}{\isadigit{0}}{\isacharbraceright}{\kern0pt}\ {\isacharparenleft}{\kern0pt}{\isasymlambda}{\isacharunderscore}{\kern0pt}{\isachardot}{\kern0pt}\ {\isadigit{1}}{\isacharparenright}{\kern0pt}\ \isaconst{sri{\isacharunderscore}{\kern0pt}tiny{\isacharunderscore}{\kern0pt}ante}\ \isaconst{sri{\isacharunderscore}{\kern0pt}noX}\ {\isacharparenleft}{\kern0pt}{\isasymlambda}{\isacharunderscore}{\kern0pt}\ {\isacharunderscore}{\kern0pt}{\isachardot}{\kern0pt}\ {\isacharbrackleft}{\kern0pt}{\isacharbrackright}{\kern0pt}{\isacharparenright}{\kern0pt}{\isacharparenright}{\kern0pt}\ {\isacharbraceleft}{\kern0pt}{\isacharbar}{\kern0pt}{\isacharbar}{\kern0pt}{\isacharbraceright}{\kern0pt}\ \isaconst{sri{\isacharunderscore}{\kern0pt}tiny{\isacharunderscore}{\kern0pt}F}\ {\isacharequal}{\kern0pt}\ {\isacharparenleft}{\kern0pt}{\isasymexists}\isabound{s}{\isachardot}{\kern0pt}\ \isaconst{sri{\isacharunderscore}{\kern0pt}host{\isachardot}{\kern0pt}rko}\ {\isacharbraceleft}{\kern0pt}{\isadigit{1}}{\isadigit{0}}{\isacharbraceright}{\kern0pt}\ {\isacharparenleft}{\kern0pt}{\isasymlambda}{\isacharunderscore}{\kern0pt}{\isachardot}{\kern0pt}\ {\isadigit{1}}{\isacharparenright}{\kern0pt}\ {\isacharparenleft}{\kern0pt}{\isasymlambda}{\isacharunderscore}{\kern0pt}{\isachardot}{\kern0pt}\ {\isadigit{0}}{\isacharparenright}{\kern0pt}\ \isaconst{sri{\isacharunderscore}{\kern0pt}tiny{\isacharunderscore}{\kern0pt}ante}\ \isaconst{sri{\isacharunderscore}{\kern0pt}noX}\ {\isacharparenleft}{\kern0pt}{\isasymlambda}{\isacharunderscore}{\kern0pt}\ {\isacharunderscore}{\kern0pt}{\isachardot}{\kern0pt}\ {\isacharbrackleft}{\kern0pt}{\isacharbrackright}{\kern0pt}{\isacharparenright}{\kern0pt}\ {\isacharparenleft}{\kern0pt}\isaconst{sri{\isacharunderscore}{\kern0pt}host{\isachardot}{\kern0pt}sri{\isacharunderscore}{\kern0pt}L}\ \isaconst{sri{\isacharunderscore}{\kern0pt}nlt}\ {\isacharbraceleft}{\kern0pt}{\isadigit{1}}{\isadigit{0}}{\isacharbraceright}{\kern0pt}\ {\isacharparenleft}{\kern0pt}{\isasymlambda}{\isacharunderscore}{\kern0pt}{\isachardot}{\kern0pt}\ {\isadigit{1}}{\isacharparenright}{\kern0pt}\ {\isacharparenleft}{\kern0pt}{\isasymlambda}{\isacharunderscore}{\kern0pt}{\isachardot}{\kern0pt}\ {\isadigit{0}}{\isacharparenright}{\kern0pt}\ \isaconst{sri{\isacharunderscore}{\kern0pt}tiny{\isacharunderscore}{\kern0pt}ante}\ \isaconst{sri{\isacharunderscore}{\kern0pt}noX}\ {\isacharparenleft}{\kern0pt}{\isasymlambda}{\isacharunderscore}{\kern0pt}\ {\isacharunderscore}{\kern0pt}{\isachardot}{\kern0pt}\ {\isacharbrackleft}{\kern0pt}{\isacharbrackright}{\kern0pt}{\isacharparenright}{\kern0pt}{\isacharparenright}{\kern0pt}\ {\isacharparenleft}{\kern0pt}{\isasymlambda}{\isacharunderscore}{\kern0pt}{\isachardot}{\kern0pt}\ \isaconst{True}{\isacharparenright}{\kern0pt}\ \isabound{s}\ \isaconst{sri{\isacharunderscore}{\kern0pt}tiny{\isacharunderscore}{\kern0pt}F}\ {\isasymlbrace}\isaconst{True}{\isasymrbrace}{\isacharparenright}{\kern0pt}}%
}%
\SNIP{Hybrids-Paper-Statements:thm:sri-two-F-derivable-0}{%
\isakeywordONE{thm}\isamarkupfalse%
\ sri{\isacharunderscore}{\kern0pt}two{\isacharunderscore}{\kern0pt}F{\isacharunderscore}{\kern0pt}derivable%
\isanewline%
}%
\SNIP{Hybrids-Paper-Statements:thm:sri-two-F-derivable-1}{%
\isa{\isaconst{prf{\isacharunderscore}{\kern0pt}derives{\isachardot}{\kern0pt}entails}\ {\isacharparenleft}{\kern0pt}\isaconst{sri{\isacharunderscore}{\kern0pt}host{\isachardot}{\kern0pt}sri{\isacharunderscore}{\kern0pt}derives}\ {\isacharbraceleft}{\kern0pt}{\isadigit{1}}{\isadigit{0}}{\isacharcomma}{\kern0pt}\ {\isadigit{1}}{\isadigit{1}}{\isacharbraceright}{\kern0pt}\ {\isacharparenleft}{\kern0pt}{\isasymlambda}{\isacharunderscore}{\kern0pt}{\isachardot}{\kern0pt}\ {\isadigit{1}}{\isacharparenright}{\kern0pt}\ \isaconst{sri{\isacharunderscore}{\kern0pt}two{\isacharunderscore}{\kern0pt}ante}\ \isaconst{sri{\isacharunderscore}{\kern0pt}noX}\ {\isacharparenleft}{\kern0pt}{\isasymlambda}{\isacharunderscore}{\kern0pt}\ {\isacharunderscore}{\kern0pt}{\isachardot}{\kern0pt}\ {\isacharbrackleft}{\kern0pt}{\isacharbrackright}{\kern0pt}{\isacharparenright}{\kern0pt}{\isacharparenright}{\kern0pt}\ {\isacharbraceleft}{\kern0pt}{\isacharbar}{\kern0pt}{\isacharbar}{\kern0pt}{\isacharbraceright}{\kern0pt}\ \isaconst{sri{\isacharunderscore}{\kern0pt}two{\isacharunderscore}{\kern0pt}F}}%
}%
\SNIP{Hybrids-Paper-Statements:thm:sri-two-ante-L-0}{%
\isakeywordONE{thm}\isamarkupfalse%
\ sri{\isacharunderscore}{\kern0pt}two{\isacharunderscore}{\kern0pt}ante{\isacharunderscore}{\kern0pt}L%
\isanewline%
}%
\SNIP{Hybrids-Paper-Statements:thm:sri-two-ante-L-1}{%
\isa{\isaconst{sri{\isacharunderscore}{\kern0pt}host{\isachardot}{\kern0pt}sri{\isacharunderscore}{\kern0pt}L}\ \isaconst{sri{\isacharunderscore}{\kern0pt}nlt}\ {\isacharbraceleft}{\kern0pt}{\isadigit{1}}{\isadigit{0}}{\isacharcomma}{\kern0pt}\ {\isadigit{1}}{\isadigit{1}}{\isacharbraceright}{\kern0pt}\ {\isacharparenleft}{\kern0pt}{\isasymlambda}{\isacharunderscore}{\kern0pt}{\isachardot}{\kern0pt}\ {\isadigit{1}}{\isacharparenright}{\kern0pt}\ \isaconst{sri{\isacharunderscore}{\kern0pt}two{\isacharunderscore}{\kern0pt}lv}\ \isaconst{sri{\isacharunderscore}{\kern0pt}two{\isacharunderscore}{\kern0pt}ante}\ \isaconst{sri{\isacharunderscore}{\kern0pt}noX}\ {\isacharparenleft}{\kern0pt}{\isasymlambda}{\isacharunderscore}{\kern0pt}\ {\isacharunderscore}{\kern0pt}{\isachardot}{\kern0pt}\ {\isacharbrackleft}{\kern0pt}{\isacharbrackright}{\kern0pt}{\isacharparenright}{\kern0pt}\ {\isacharparenleft}{\kern0pt}\isaconst{sri{\isacharunderscore}{\kern0pt}two{\isacharunderscore}{\kern0pt}lv}\ {\isadigit{1}}{\isadigit{1}}{\isacharparenright}{\kern0pt}\ \isaconst{sri{\isacharunderscore}{\kern0pt}two{\isacharunderscore}{\kern0pt}A}}%
}%
\SNIP{Hybrids-Paper-Statements:thm:ir-false-eqE-0}{%
\isakeywordONE{thm}\isamarkupfalse%
\ ir{\isacharunderscore}{\kern0pt}false{\isacharunderscore}{\kern0pt}eqE%
\isanewline%
}%
\SNIP{Hybrids-Paper-Statements:thm:ir-false-eqE-1}{%
\isa{\isavar{{\isasymGamma}}\ {\isasymturnstile}\ \isavar{a}\ \isactrlbold {\isacharequal}{\kern0pt}\ \isactrlbold n{\isadigit{0}}\ {\isasymLongrightarrow}\ \isavar{{\isasymGamma}}\ {\isasymturnstile}\ \isactrlbold {\isasymnot}\isavar{a}}%
}%
\SNIP{Hybrids-Paper-Statements:thm:ir-false-eqI-0}{%
\isakeywordONE{thm}\isamarkupfalse%
\ ir{\isacharunderscore}{\kern0pt}false{\isacharunderscore}{\kern0pt}eqI%
\isanewline%
}%
\SNIP{Hybrids-Paper-Statements:thm:ir-false-eqI-1}{%
\isa{\isavar{{\isasymGamma}}\ {\isasymturnstile}\ \isactrlbold {\isasymnot}\isavar{a}\ {\isasymLongrightarrow}\ \isavar{{\isasymGamma}}\ {\isasymturnstile}\ \isavar{a}\ \isactrlbold {\isacharequal}{\kern0pt}\ \isactrlbold n{\isadigit{0}}}%
}%
\SNIP{Hybrids-Paper-Statements:thm:ir-impI1-0}{%
\isakeywordONE{thm}\isamarkupfalse%
\ ir{\isacharunderscore}{\kern0pt}impI{\isadigit{1}}%
\isanewline%
}%
\SNIP{Hybrids-Paper-Statements:thm:ir-impI1-1}{%
\isa{{\isasymlbrakk}\isavar{{\isasymGamma}}\ {\isasymturnstile}\ \isactrlbold {\isasymnot}\isavar{a}{\isacharsemicolon}{\kern0pt}\ \isaconst{wft}\ \isavar{c}{\isasymrbrakk}\ {\isasymLongrightarrow}\ \isavar{{\isasymGamma}}\ {\isasymturnstile}\ \isavar{a}\ \isactrlbold {\isasymlongrightarrow}\ \isavar{c}}%
}%
\SNIP{Hybrids-Paper-Statements:thm:ir-impI2-0}{%
\isakeywordONE{thm}\isamarkupfalse%
\ ir{\isacharunderscore}{\kern0pt}impI{\isadigit{2}}%
\isanewline%
}%
\SNIP{Hybrids-Paper-Statements:thm:ir-impI2-1}{%
\isa{{\isasymlbrakk}\isavar{{\isasymGamma}}\ {\isasymturnstile}\ \isavar{c}{\isacharsemicolon}{\kern0pt}\ \isaconst{wft}\ \isavar{a}{\isasymrbrakk}\ {\isasymLongrightarrow}\ \isavar{{\isasymGamma}}\ {\isasymturnstile}\ \isavar{a}\ \isactrlbold {\isasymlongrightarrow}\ \isavar{c}}%
}%
\SNIP{Hybrids-Paper-Statements:thm:n2pr-trmNegI-0}{%
\isakeywordONE{thm}\isamarkupfalse%
\ n{\isadigit{2}}pr{\isacharunderscore}{\kern0pt}trmNegI%
\isanewline%
}%
\SNIP{Hybrids-Paper-Statements:thm:n2pr-trmNegI-1}{%
\isa{\isaconst{n{\isadigit{2}}pr}\ {\isacharparenleft}{\kern0pt}{\isasymlambda}\isabound{x}\ \isabound{y}{\isachardot}{\kern0pt}\ {\isasymlbrace}\isavar{a}\ \isabound{x}\ \isabound{y}{\isasymrbrace}{\isacharparenright}{\kern0pt}\ {\isasymLongrightarrow}\ \isaconst{n{\isadigit{2}}pr}\ {\isacharparenleft}{\kern0pt}{\isasymlambda}\isabound{x}\ \isabound{y}{\isachardot}{\kern0pt}\ {\isasymlbrace}\isactrlbold {\isasymnot}\isavar{a}\ \isabound{x}\ \isabound{y}{\isasymrbrace}{\isacharparenright}{\kern0pt}}%
}%
\SNIP{Hybrids-Paper-Statements:context:coding-0}{%
\isakeywordONE{context}\isamarkupfalse%
\ coding%
}%
\SNIP{Hybrids-Paper-Statements:thm:decode-encode-0}{%
\isakeywordONE{thm}\isamarkupfalse%
\ decode{\isacharunderscore}{\kern0pt}encode%
\isanewline%
}%
\SNIP{Hybrids-Paper-Statements:thm:decode-encode-1}{%
\isa{\isaconst{decode}\ {\isasymlbrace}\isavar{x}{\isasymrbrace}\ {\isacharequal}{\kern0pt}\ \isavar{x}}%
}%
\SNIP{Hybrids-Paper-Statements:thm:encode-eq-0}{%
\isakeywordONE{thm}\isamarkupfalse%
\ encode{\isacharunderscore}{\kern0pt}eq%
\isanewline%
}%
\SNIP{Hybrids-Paper-Statements:thm:encode-eq-1}{%
\isa{{\isacharparenleft}{\kern0pt}{\isasymlbrace}\isavar{x}{\isasymrbrace}\ {\isacharequal}{\kern0pt}\ {\isasymlbrace}\isavar{y}{\isasymrbrace}{\isacharparenright}{\kern0pt}\ {\isacharequal}{\kern0pt}\ {\isacharparenleft}{\kern0pt}\isavar{x}\ {\isacharequal}{\kern0pt}\ \isavar{y}{\isacharparenright}{\kern0pt}}%
}%
\SNIP{Hybrids-Paper-Statements:thm:encode-bool-false-0}{%
\isakeywordONE{thm}\isamarkupfalse%
\ encode{\isacharunderscore}{\kern0pt}bool{\isacharunderscore}{\kern0pt}false%
\isanewline%
}%
\SNIP{Hybrids-Paper-Statements:thm:encode-bool-false-1}{%
\isa{{\isasymlbrace}\isaconst{False}{\isasymrbrace}\ {\isacharequal}{\kern0pt}\ {\isadigit{0}}}%
}%
\SNIP{Hybrids-Paper-Statements:thm:encode-bool-true-0}{%
\isakeywordONE{thm}\isamarkupfalse%
\ encode{\isacharunderscore}{\kern0pt}bool{\isacharunderscore}{\kern0pt}true%
\isanewline%
}%
\SNIP{Hybrids-Paper-Statements:thm:encode-bool-true-1}{%
\isa{{\isasymlbrace}\isaconst{True}{\isasymrbrace}\ {\isacharequal}{\kern0pt}\ {\isadigit{1}}}%
}%
\SNIP{Hybrids-Paper-Statements:thm:encode-trm-inj-0}{%
\isakeywordONE{thm}\isamarkupfalse%
\ encode{\isacharunderscore}{\kern0pt}trm{\isacharunderscore}{\kern0pt}inj%
}%
\SNIP{Hybrids-Paper-Statements:thm:grk-dec-enc-0}{%
\isakeywordONE{thm}\isamarkupfalse%
\ grk{\isacharunderscore}{\kern0pt}dec{\isacharunderscore}{\kern0pt}enc%
\isanewline%
}%
\SNIP{Hybrids-Paper-Statements:thm:grk-dec-enc-1}{%
\isa{\isaconst{grk{\isacharunderscore}{\kern0pt}dec}\ {\isacharparenleft}{\kern0pt}\isaconst{grk{\isacharunderscore}{\kern0pt}enc}\ \isavar{x}{\isacharparenright}{\kern0pt}\ {\isacharequal}{\kern0pt}\ \isaconst{Some}\ \isavar{x}}%
}%
\SNIP{Hybrids-Paper-Statements:thm:grk-enc-ge-0}{%
\isakeywordONE{thm}\isamarkupfalse%
\ grk{\isacharunderscore}{\kern0pt}enc{\isacharunderscore}{\kern0pt}ge%
\isanewline%
}%
\SNIP{Hybrids-Paper-Statements:thm:grk-enc-ge-1}{%
\isa{{\isadigit{1}}{\isadigit{0}}{\isadigit{0}}{\isadigit{0}}\ {\isasymle}\ \isaconst{grk{\isacharunderscore}{\kern0pt}enc}\ \isavar{x}}%
}%
\SNIP{Hybrids-Paper-Statements:thm:grk-enc-inj-0}{%
\isakeywordONE{thm}\isamarkupfalse%
\ grk{\isacharunderscore}{\kern0pt}enc{\isacharunderscore}{\kern0pt}inj%
\isanewline%
}%
\SNIP{Hybrids-Paper-Statements:thm:grk-enc-inj-1}{%
\isa{\isaconst{inj}\ \isaconst{grk{\isacharunderscore}{\kern0pt}enc}}%
}%
\SNIP{Hybrids-Paper-Statements:thm:n2pr-grk-mem-0}{%
\isakeywordONE{thm}\isamarkupfalse%
\ n{\isadigit{2}}pr{\isacharunderscore}{\kern0pt}grk{\isacharunderscore}{\kern0pt}mem%
\isanewline%
}%
\SNIP{Hybrids-Paper-Statements:thm:n2pr-grk-mem-1}{%
\isa{\isaconst{n{\isadigit{2}}pr}\ {\isacharparenleft}{\kern0pt}{\isasymlambda}\isabound{x}\ \isabound{y}{\isachardot}{\kern0pt}\ {\isasymlbrace}\isabound{x}\ {\isasymin}\ \isaconst{grk{\isacharunderscore}{\kern0pt}E}{\isasymrbrace}{\isacharparenright}{\kern0pt}}%
}%
\SNIP{Hybrids-Paper-Statements:thm:n2pr-iff-pr2fi-0}{%
\isakeywordONE{thm}\isamarkupfalse%
\ n{\isadigit{2}}pr{\isacharunderscore}{\kern0pt}iff{\isacharunderscore}{\kern0pt}pr{\isadigit{2}}fi%
\isanewline%
}%
\SNIP{Hybrids-Paper-Statements:thm:n2pr-iff-pr2fi-1}{%
\isa{\isaconst{n{\isadigit{2}}pr}\ \isavar{f}\ {\isacharequal}{\kern0pt}\ {\isacharparenleft}{\kern0pt}{\isasymexists}\isabound{i}{\isachardot}{\kern0pt}\ \isaconst{pr{\isadigit{2}}fi}\ \isabound{i}\ {\isacharequal}{\kern0pt}\ \isavar{f}{\isacharparenright}{\kern0pt}}%
}%
\SNIP{Hybrids-Paper-Statements:thm:n2pr-trm-subl-0}{%
\isakeywordONE{thm}\isamarkupfalse%
\ n{\isadigit{2}}pr{\isacharunderscore}{\kern0pt}trm{\isacharunderscore}{\kern0pt}subl%
\isanewline%
}%
\SNIP{Hybrids-Paper-Statements:thm:n2pr-trm-subl-1}{%
\isa{{\isasymlbrakk}\isaconst{n{\isadigit{2}}pr}\ {\isacharparenleft}{\kern0pt}{\isasymlambda}\isabound{x}\ \isabound{y}{\isachardot}{\kern0pt}\ {\isasymlbrace}\isavar{M}\ \isabound{x}\ \isabound{y}{\isasymrbrace}{\isacharparenright}{\kern0pt}{\isacharsemicolon}{\kern0pt}\ \isaconst{n{\isadigit{2}}pr}\ {\isacharparenleft}{\kern0pt}{\isasymlambda}\isabound{x}\ \isabound{y}{\isachardot}{\kern0pt}\ {\isasymlbrace}\isavar{t}\ \isabound{x}\ \isabound{y}{\isasymrbrace}{\isacharparenright}{\kern0pt}{\isasymrbrakk}\ {\isasymLongrightarrow}\ \isaconst{n{\isadigit{2}}pr}\ {\isacharparenleft}{\kern0pt}{\isasymlambda}\isabound{x}\ \isabound{y}{\isachardot}{\kern0pt}\ {\isasymlbrace}\isaconst{trm{\isacharunderscore}{\kern0pt}subl}\ {\isacharparenleft}{\kern0pt}\isavar{M}\ \isabound{x}\ \isabound{y}{\isacharparenright}{\kern0pt}\ {\isacharparenleft}{\kern0pt}\isavar{t}\ \isabound{x}\ \isabound{y}{\isacharparenright}{\kern0pt}{\isasymrbrace}{\isacharparenright}{\kern0pt}}%
}%
\SNIP{Hybrids-Paper-Statements:thm:not-recs-diagK-0}{%
\isakeywordONE{thm}\isamarkupfalse%
\ not{\isacharunderscore}{\kern0pt}recs{\isacharunderscore}{\kern0pt}diagK%
\isanewline%
}%
\SNIP{Hybrids-Paper-Statements:thm:not-recs-diagK-1}{%
\isa{{\isasymnot}\ \isaconst{recs}\ \isaconst{diagK}}%
}%
\SNIP{Hybrids-Paper-Statements:thm:not-rens-compl-diagK-0}{%
\isakeywordONE{thm}\isamarkupfalse%
\ not{\isacharunderscore}{\kern0pt}rens{\isacharunderscore}{\kern0pt}compl{\isacharunderscore}{\kern0pt}diagK%
\isanewline%
}%
\SNIP{Hybrids-Paper-Statements:thm:not-rens-compl-diagK-1}{%
\isa{{\isasymnot}\ \isaconst{rens}\ {\isacharparenleft}{\kern0pt}{\isacharminus}{\kern0pt}\ \isaconst{diagK}{\isacharparenright}{\kern0pt}}%
}%
\SNIP{Hybrids-Paper-Statements:thm:recs-precomp-0}{%
\isakeywordONE{thm}\isamarkupfalse%
\ recs{\isacharunderscore}{\kern0pt}precomp%
\isanewline%
}%
\SNIP{Hybrids-Paper-Statements:thm:recs-precomp-1}{%
\isa{{\isasymlbrakk}\isaconst{recs}\ \isavar{S}{\isacharsemicolon}{\kern0pt}\ \isaconst{n{\isadigit{2}}pr}\ {\isacharparenleft}{\kern0pt}{\isasymlambda}\isabound{x}\ \isabound{y}{\isachardot}{\kern0pt}\ \isavar{g}\ \isabound{x}{\isacharparenright}{\kern0pt}{\isasymrbrakk}\ {\isasymLongrightarrow}\ \isaconst{recs}\ {\isacharbraceleft}{\kern0pt}\isabound{x}{\isachardot}{\kern0pt}\ \isavar{g}\ \isabound{x}\ {\isasymin}\ \isavar{S}{\isacharbraceright}{\kern0pt}}%
}%
\SNIP{Hybrids-Paper-Statements:thm:rim-tsz-Dc-0}{%
\isakeywordONE{thm}\isamarkupfalse%
\ rim{\isacharunderscore}{\kern0pt}tsz{\isacharunderscore}{\kern0pt}Dc%
\isanewline%
}%
\SNIP{Hybrids-Paper-Statements:thm:rim-tsz-Dc-1}{%
\isa{\isaconst{rim{\isacharunderscore}{\kern0pt}tsz}\ {\isacharparenleft}{\kern0pt}\isaconst{rim{\isacharunderscore}{\kern0pt}Dc}\ \isavar{X}{\isacharparenright}{\kern0pt}\ {\isacharequal}{\kern0pt}\ \isaconst{rim{\isacharunderscore}{\kern0pt}tsz}\ \isavar{X}}%
}%
\SNIP{Hybrids-Paper-Statements:thm:rim-tsz-subT-0}{%
\isakeywordONE{thm}\isamarkupfalse%
\ rim{\isacharunderscore}{\kern0pt}tsz{\isacharunderscore}{\kern0pt}subT%
\isanewline%
}%
\SNIP{Hybrids-Paper-Statements:thm:rim-tsz-subT-1}{%
\isa{\isaconst{rim{\isacharunderscore}{\kern0pt}tsz}\ {\isacharparenleft}{\kern0pt}\isaconst{gms{\isacharunderscore}{\kern0pt}subT}\ \isavar{{\isasymsigma}}\ \isavar{A}{\isacharparenright}{\kern0pt}\ {\isacharequal}{\kern0pt}\ \isaconst{rim{\isacharunderscore}{\kern0pt}tsz}\ \isavar{A}}%
}%
\SNIP{Hybrids-Paper-Statements:thm:rkg-U-eT-0}{%
\isakeywordONE{thm}\isamarkupfalse%
\ rkg{\isacharunderscore}{\kern0pt}U{\isacharunderscore}{\kern0pt}eT%
\isanewline%
}%
\SNIP{Hybrids-Paper-Statements:thm:rkg-U-eT-1}{%
\isa{\isaconst{rkg{\isacharunderscore}{\kern0pt}U}\ {\isacharparenleft}{\kern0pt}\isaconst{rkg{\isacharunderscore}{\kern0pt}eT}\ \isavar{A}{\isacharparenright}{\kern0pt}\ {\isacharequal}{\kern0pt}\ \isaconst{rim{\isacharunderscore}{\kern0pt}U}\ \isavar{A}}%
}%
\SNIP{Hybrids-Paper-Statements:thm:rkg-canonT-iff-0}{%
\isakeywordONE{thm}\isamarkupfalse%
\ rkg{\isacharunderscore}{\kern0pt}canonT{\isacharunderscore}{\kern0pt}iff%
\isanewline%
}%
\SNIP{Hybrids-Paper-Statements:thm:rkg-canonT-iff-1}{%
\isa{{\isacharparenleft}{\kern0pt}\isaconst{rkg{\isacharunderscore}{\kern0pt}back}\ {\isacharparenleft}{\kern0pt}\isaconst{rkg{\isacharunderscore}{\kern0pt}iT}\ \isavar{m}{\isacharparenright}{\kern0pt}\ {\isacharequal}{\kern0pt}\ \isavar{m}{\isacharparenright}{\kern0pt}\ {\isacharequal}{\kern0pt}\ {\isacharparenleft}{\kern0pt}\isavar{m}\ {\isasymin}\ \isaconst{range}\ \isaconst{grk{\isacharunderscore}{\kern0pt}encT}{\isacharparenright}{\kern0pt}}%
}%
\SNIP{Hybrids-Paper-Statements:thm:rkg-cov-0}{%
\isakeywordONE{thm}\isamarkupfalse%
\ rkg{\isacharunderscore}{\kern0pt}cov%
\isanewline%
}%
\SNIP{Hybrids-Paper-Statements:thm:rkg-cov-1}{%
\isa{{\isasymlbrakk}\isaconst{n{\isadigit{2}}pr}\ \isavar{H}{\isacharsemicolon}{\kern0pt}\ {\isasymAnd}\isabound{y}\ \isabound{h}{\isachardot}{\kern0pt}\ {\isacharparenleft}{\kern0pt}{\isasymAnd}\isabound{e}{\isachardot}{\kern0pt}\ \isabound{e}\ {\isasymle}\ \isabound{y}\ {\isasymLongrightarrow}\ \isaconst{nth{\isacharunderscore}{\kern0pt}enc}\ \isabound{h}\ {\isacharparenleft}{\kern0pt}\isabound{y}\ {\isacharminus}{\kern0pt}\ \isabound{e}{\isacharparenright}{\kern0pt}\ {\isacharequal}{\kern0pt}\ \isavar{F}\ \isabound{e}{\isacharparenright}{\kern0pt}\ {\isasymLongrightarrow}\ \isavar{H}\ \isabound{y}\ \isabound{h}\ {\isacharequal}{\kern0pt}\ \isavar{F}\ {\isacharparenleft}{\kern0pt}\isaconst{Suc}\ \isabound{y}{\isacharparenright}{\kern0pt}{\isasymrbrakk}\ {\isasymLongrightarrow}\ \isaconst{n{\isadigit{2}}pr}\ {\isacharparenleft}{\kern0pt}{\isasymlambda}\isabound{x}{\isachardot}{\kern0pt}\ \isavar{F}{\isacharparenright}{\kern0pt}}%
}%
\SNIP{Hybrids-Paper-Statements:thm:rkg-e-free-0}{%
\isakeywordONE{thm}\isamarkupfalse%
\ rkg{\isacharunderscore}{\kern0pt}e{\isacharunderscore}{\kern0pt}free%
\isanewline%
}%
\SNIP{Hybrids-Paper-Statements:thm:rkg-e-free-1}{%
\isa{{\isacharparenleft}{\kern0pt}\isavar{i}\ {\isasymin}\ \isaconst{rim{\isacharunderscore}{\kern0pt}fvT}\ \isavar{A}{\isacharparenright}{\kern0pt}\ {\isacharequal}{\kern0pt}\ \isaconst{trm{\isacharunderscore}{\kern0pt}free}\ \isavar{i}\ {\isacharparenleft}{\kern0pt}\isaconst{rkg{\isacharunderscore}{\kern0pt}eT}\ \isavar{A}{\isacharparenright}{\kern0pt}\isasep\isanewline%
}%
\SNIP{Hybrids-Paper-Statements:thm:rkg-e-free-2}{%
{\isacharparenleft}{\kern0pt}\isavar{i}\ {\isasymin}\ \isaconst{gmk{\isacharunderscore}{\kern0pt}fv}\ \isavar{t}{\isacharparenright}{\kern0pt}\ {\isacharequal}{\kern0pt}\ \isaconst{trm{\isacharunderscore}{\kern0pt}free}\ \isavar{i}\ {\isacharparenleft}{\kern0pt}\isaconst{rkg{\isacharunderscore}{\kern0pt}eO}\ \isavar{t}{\isacharparenright}{\kern0pt}}%
}%
\SNIP{Hybrids-Paper-Statements:thm:rkg-e-inj-0}{%
\isakeywordONE{thm}\isamarkupfalse%
\ rkg{\isacharunderscore}{\kern0pt}e{\isacharunderscore}{\kern0pt}inj%
\isanewline%
}%
\SNIP{Hybrids-Paper-Statements:thm:rkg-e-inj-1}{%
\isa{\isaconst{rkg{\isacharunderscore}{\kern0pt}eT}\ \isavar{A}\ {\isacharequal}{\kern0pt}\ \isaconst{rkg{\isacharunderscore}{\kern0pt}eT}\ \isavar{B}\ {\isasymLongrightarrow}\ \isavar{A}\ {\isacharequal}{\kern0pt}\ \isavar{B}\isasep\isanewline%
}%
\SNIP{Hybrids-Paper-Statements:thm:rkg-e-inj-2}{%
\isaconst{rkg{\isacharunderscore}{\kern0pt}eO}\ \isavar{t}\ {\isacharequal}{\kern0pt}\ \isaconst{rkg{\isacharunderscore}{\kern0pt}eO}\ \isavar{s}\ {\isasymLongrightarrow}\ \isavar{t}\ {\isacharequal}{\kern0pt}\ \isavar{s}}%
}%
\SNIP{Hybrids-Paper-Statements:thm:rkg-e-ren-0}{%
\isakeywordONE{thm}\isamarkupfalse%
\ rkg{\isacharunderscore}{\kern0pt}e{\isacharunderscore}{\kern0pt}ren%
\isanewline%
}%
\SNIP{Hybrids-Paper-Statements:thm:rkg-e-ren-1}{%
\isa{\isaconst{rkg{\isacharunderscore}{\kern0pt}eT}\ {\isacharparenleft}{\kern0pt}\isaconst{gms{\isacharunderscore}{\kern0pt}renT}\ \isavar{r}\ \isavar{A}{\isacharparenright}{\kern0pt}\ {\isacharequal}{\kern0pt}\ \isaconst{trm{\isacharunderscore}{\kern0pt}subf}\ {\isacharparenleft}{\kern0pt}{\isasymlambda}\isabound{i}{\isachardot}{\kern0pt}\ \isaconst{trmVar}\ {\isacharparenleft}{\kern0pt}\isavar{r}\ \isabound{i}{\isacharparenright}{\kern0pt}{\isacharparenright}{\kern0pt}\ {\isacharparenleft}{\kern0pt}\isaconst{rkg{\isacharunderscore}{\kern0pt}eT}\ \isavar{A}{\isacharparenright}{\kern0pt}\isasep\isanewline%
}%
\SNIP{Hybrids-Paper-Statements:thm:rkg-e-ren-2}{%
\isaconst{rkg{\isacharunderscore}{\kern0pt}eO}\ {\isacharparenleft}{\kern0pt}\isaconst{gms{\isacharunderscore}{\kern0pt}renO}\ \isavar{r}\ \isavar{t}{\isacharparenright}{\kern0pt}\ {\isacharequal}{\kern0pt}\ \isaconst{trm{\isacharunderscore}{\kern0pt}subf}\ {\isacharparenleft}{\kern0pt}{\isasymlambda}\isabound{i}{\isachardot}{\kern0pt}\ \isaconst{trmVar}\ {\isacharparenleft}{\kern0pt}\isavar{r}\ \isabound{i}{\isacharparenright}{\kern0pt}{\isacharparenright}{\kern0pt}\ {\isacharparenleft}{\kern0pt}\isaconst{rkg{\isacharunderscore}{\kern0pt}eO}\ \isavar{t}{\isacharparenright}{\kern0pt}}%
}%
\SNIP{Hybrids-Paper-Statements:thm:rkg-grk-E-iff-0}{%
\isakeywordONE{thm}\isamarkupfalse%
\ rkg{\isacharunderscore}{\kern0pt}grk{\isacharunderscore}{\kern0pt}E{\isacharunderscore}{\kern0pt}iff%
\isanewline%
}%
\SNIP{Hybrids-Paper-Statements:thm:rkg-grk-E-iff-1}{%
\isa{{\isacharparenleft}{\kern0pt}\isavar{k}\ {\isasymin}\ \isaconst{grk{\isacharunderscore}{\kern0pt}E}{\isacharparenright}{\kern0pt}\ {\isacharequal}{\kern0pt}\ {\isacharparenleft}{\kern0pt}{\isadigit{1}}{\isadigit{0}}{\isadigit{0}}{\isadigit{0}}\ {\isasymle}\ \isavar{k}\ {\isasymand}\ \isaconst{rkg{\isacharunderscore}{\kern0pt}back}\ {\isacharparenleft}{\kern0pt}\isaconst{rkg{\isacharunderscore}{\kern0pt}iT}\ {\isacharparenleft}{\kern0pt}\isaconst{cpx}\ {\isacharparenleft}{\kern0pt}\isavar{k}\ {\isacharminus}{\kern0pt}\ {\isadigit{1}}{\isadigit{0}}{\isadigit{0}}{\isadigit{0}}{\isacharparenright}{\kern0pt}{\isacharparenright}{\kern0pt}{\isacharparenright}{\kern0pt}\ {\isacharequal}{\kern0pt}\ \isaconst{cpx}\ {\isacharparenleft}{\kern0pt}\isavar{k}\ {\isacharminus}{\kern0pt}\ {\isadigit{1}}{\isadigit{0}}{\isadigit{0}}{\isadigit{0}}{\isacharparenright}{\kern0pt}{\isacharparenright}{\kern0pt}}%
}%
\SNIP{Hybrids-Paper-Statements:thm:rkg-iT-enc-0}{%
\isakeywordONE{thm}\isamarkupfalse%
\ rkg{\isacharunderscore}{\kern0pt}iT{\isacharunderscore}{\kern0pt}enc%
\isanewline%
}%
\SNIP{Hybrids-Paper-Statements:thm:rkg-iT-enc-1}{%
\isa{\isaconst{rkg{\isacharunderscore}{\kern0pt}iT}\ {\isacharparenleft}{\kern0pt}\isaconst{grk{\isacharunderscore}{\kern0pt}encT}\ \isavar{D}{\isacharparenright}{\kern0pt}\ {\isacharequal}{\kern0pt}\ \isaconst{rkg{\isacharunderscore}{\kern0pt}eT}\ \isavar{D}}%
}%
\SNIP{Hybrids-Paper-Statements:thm:rkg-key-eT-0}{%
\isakeywordONE{thm}\isamarkupfalse%
\ rkg{\isacharunderscore}{\kern0pt}key{\isacharunderscore}{\kern0pt}eT%
\isanewline%
}%
\SNIP{Hybrids-Paper-Statements:thm:rkg-key-eT-1}{%
\isa{\isaconst{rkg{\isacharunderscore}{\kern0pt}key}\ {\isacharparenleft}{\kern0pt}\isaconst{rkg{\isacharunderscore}{\kern0pt}eT}\ \isavar{A}{\isacharparenright}{\kern0pt}\ {\isacharequal}{\kern0pt}\ \isaconst{grk{\isacharunderscore}{\kern0pt}enc}\ {\isacharparenleft}{\kern0pt}\isaconst{rim{\isacharunderscore}{\kern0pt}Dc}\ \isavar{A}{\isacharcomma}{\kern0pt}\ \isaconst{length}\ {\isacharparenleft}{\kern0pt}\isaconst{rim{\isacharunderscore}{\kern0pt}U}\ \isavar{A}{\isacharparenright}{\kern0pt}{\isacharparenright}{\kern0pt}}%
}%
\SNIP{Hybrids-Paper-Statements:thm:rkg-ren-eT-0}{%
\isakeywordONE{thm}\isamarkupfalse%
\ rkg{\isacharunderscore}{\kern0pt}ren{\isacharunderscore}{\kern0pt}eT%
\isanewline%
}%
\SNIP{Hybrids-Paper-Statements:thm:rkg-ren-eT-1}{%
\isa{\isaconst{rkg{\isacharunderscore}{\kern0pt}ren}\ {\isacharparenleft}{\kern0pt}\isaconst{rim{\isacharunderscore}{\kern0pt}U}\ \isavar{A}{\isacharparenright}{\kern0pt}\ {\isacharparenleft}{\kern0pt}\isaconst{rkg{\isacharunderscore}{\kern0pt}eT}\ \isavar{A}{\isacharparenright}{\kern0pt}\ {\isacharequal}{\kern0pt}\ \isaconst{rkg{\isacharunderscore}{\kern0pt}eT}\ {\isacharparenleft}{\kern0pt}\isaconst{rim{\isacharunderscore}{\kern0pt}Dc}\ \isavar{A}{\isacharparenright}{\kern0pt}}%
}%
\SNIP{Hybrids-Paper-Statements:thm:rkg-trm-rec-pr-0}{%
\isakeywordONE{thm}\isamarkupfalse%
\ rkg{\isacharunderscore}{\kern0pt}trm{\isacharunderscore}{\kern0pt}rec{\isacharunderscore}{\kern0pt}pr%
\isanewline%
}%
\SNIP{Hybrids-Paper-Statements:thm:rkg-trm-rec-pr-1}{%
\isa{{\isasymlbrakk}{\isasymAnd}\isabound{i}{\isachardot}{\kern0pt}\ \isavar{f}\ {\isacharparenleft}{\kern0pt}\isaconst{trmVar}\ \isabound{i}{\isacharparenright}{\kern0pt}\ {\isacharequal}{\kern0pt}\ \isavar{gV}\ \isabound{i}{\isacharsemicolon}{\kern0pt}\ {\isasymAnd}\isabound{op}\ \isabound{nb}\ \isabound{T}{\isachardot}{\kern0pt}\ \isavar{f}\ {\isacharparenleft}{\kern0pt}\isaconst{trmOpr}\ \isabound{op}\ \isabound{nb}\ \isabound{T}{\isacharparenright}{\kern0pt}\ {\isacharequal}{\kern0pt}\ \isavar{gO}\ \isabound{op}\ \isabound{nb}\ \isabound{T}\ {\isacharparenleft}{\kern0pt}\isaconst{map}\ \isavar{f}\ \isabound{T}{\isacharparenright}{\kern0pt}{\isacharsemicolon}{\kern0pt}\ {\isasymAnd}\isabound{p}{\isachardot}{\kern0pt}\ \isaconst{n{\isadigit{2}}pr}\ \isabound{p}\ {\isasymLongrightarrow}\ \isaconst{n{\isadigit{2}}pr}\ {\isacharparenleft}{\kern0pt}{\isasymlambda}\isabound{x}\ \isabound{y}{\isachardot}{\kern0pt}\ {\isasymlbrace}\isavar{gV}\ {\isacharparenleft}{\kern0pt}\isabound{p}\ \isabound{x}\ \isabound{y}{\isacharparenright}{\kern0pt}{\isasymrbrace}{\isacharparenright}{\kern0pt}{\isacharsemicolon}{\kern0pt}\ {\isasymAnd}\isabound{p{\isadigit{1}}}\ \isabound{p{\isadigit{2}}}\ \isabound{p{\isadigit{3}}}\ \isabound{p{\isadigit{4}}}{\isachardot}{\kern0pt}\ {\isasymlbrakk}\isaconst{n{\isadigit{2}}pr}\ \isabound{p{\isadigit{1}}}{\isacharsemicolon}{\kern0pt}\ \isaconst{n{\isadigit{2}}pr}\ \isabound{p{\isadigit{2}}}{\isacharsemicolon}{\kern0pt}\ \isaconst{n{\isadigit{2}}pr}\ {\isacharparenleft}{\kern0pt}{\isasymlambda}\isabound{x}\ \isabound{y}{\isachardot}{\kern0pt}\ {\isasymlbrace}\isabound{p{\isadigit{3}}}\ \isabound{x}\ \isabound{y}{\isasymrbrace}{\isacharparenright}{\kern0pt}{\isacharsemicolon}{\kern0pt}\ \isaconst{n{\isadigit{2}}pr}\ {\isacharparenleft}{\kern0pt}{\isasymlambda}\isabound{x}\ \isabound{y}{\isachardot}{\kern0pt}\ {\isasymlbrace}\isabound{p{\isadigit{4}}}\ \isabound{x}\ \isabound{y}{\isasymrbrace}{\isacharparenright}{\kern0pt}{\isasymrbrakk}\ {\isasymLongrightarrow}\ \isaconst{n{\isadigit{2}}pr}\ {\isacharparenleft}{\kern0pt}{\isasymlambda}\isabound{x}\ \isabound{y}{\isachardot}{\kern0pt}\ {\isasymlbrace}\isavar{gO}\ {\isacharparenleft}{\kern0pt}\isabound{p{\isadigit{1}}}\ \isabound{x}\ \isabound{y}{\isacharparenright}{\kern0pt}\ {\isacharparenleft}{\kern0pt}\isabound{p{\isadigit{2}}}\ \isabound{x}\ \isabound{y}{\isacharparenright}{\kern0pt}\ {\isacharparenleft}{\kern0pt}\isabound{p{\isadigit{3}}}\ \isabound{x}\ \isabound{y}{\isacharparenright}{\kern0pt}\ {\isacharparenleft}{\kern0pt}\isabound{p{\isadigit{4}}}\ \isabound{x}\ \isabound{y}{\isacharparenright}{\kern0pt}{\isasymrbrace}{\isacharparenright}{\kern0pt}{\isasymrbrakk}\ {\isasymLongrightarrow}\ \isaconst{n{\isadigit{2}}pr}\ {\isacharparenleft}{\kern0pt}{\isasymlambda}\isabound{x}\ \isabound{y}{\isachardot}{\kern0pt}\ {\isasymlbrace}\isavar{f}\ {\isacharparenleft}{\kern0pt}\isaconst{decode}\ \isabound{x}{\isacharparenright}{\kern0pt}{\isasymrbrace}{\isacharparenright}{\kern0pt}}%
}%
\SNIP{Hybrids-Paper-Statements:thm:rkt-grk-ante-tmpl-0}{%
\isakeywordONE{thm}\isamarkupfalse%
\ rkt{\isacharunderscore}{\kern0pt}grk{\isacharunderscore}{\kern0pt}ante{\isacharunderscore}{\kern0pt}tmpl%
\isanewline%
}%
\SNIP{Hybrids-Paper-Statements:thm:rkt-grk-ante-tmpl-1}{%
\isa{{\isadigit{3}}\ {\isasymle}\ \isaconst{length}\ \isavar{ts}\ {\isasymLongrightarrow}\ \isaconst{grk{\isacharunderscore}{\kern0pt}ante}\ {\isacharparenleft}{\kern0pt}\isaconst{grk{\isacharunderscore}{\kern0pt}enc}\ {\isacharparenleft}{\kern0pt}\isavar{D}{\isacharcomma}{\kern0pt}\ \isavar{n}{\isacharparenright}{\kern0pt}{\isacharparenright}{\kern0pt}\ \isavar{ts}\ {\isacharequal}{\kern0pt}\ \isaconst{rga{\isachardot}{\kern0pt}cmLk}\ \isavar{ts}\ {\isasymdownharpoonleft}\ \isaconst{rga{\isachardot}{\kern0pt}rktHT}\ \isaconst{grk{\isacharunderscore}{\kern0pt}imp}\ \isavar{D}}%
}%
\SNIP{Hybrids-Paper-Statements:thm:rku-ren-cong-0}{%
\isakeywordONE{thm}\isamarkupfalse%
\ rku{\isacharunderscore}{\kern0pt}ren{\isacharunderscore}{\kern0pt}cong%
\isanewline%
}%
\SNIP{Hybrids-Paper-Statements:thm:rku-ren-cong-1}{%
\isa{{\isasymlbrakk}\isaconst{sri{\isacharunderscore}{\kern0pt}ok}\ \isavar{E}\ {\isacharparenleft}{\kern0pt}{\isasymlambda}\isabound{j}{\isachardot}{\kern0pt}\ \isavar{f}\ \isabound{j}\ {\isacharequal}{\kern0pt}\ \isavar{g}\ \isabound{j}{\isacharparenright}{\kern0pt}\ \isavar{t}{\isacharsemicolon}{\kern0pt}\ {\isasymAnd}\isabound{j}{\isachardot}{\kern0pt}\ \isabound{j}\ {\isasymnotin}\ \isavar{E}\ {\isasymLongrightarrow}\ \isavar{f}\ \isabound{j}\ {\isacharequal}{\kern0pt}\ \isavar{g}\ \isabound{j}{\isasymrbrakk}\ {\isasymLongrightarrow}\ \isaconst{rku{\isacharunderscore}{\kern0pt}ren}\ \isavar{f}\ \isavar{t}\ {\isacharequal}{\kern0pt}\ \isaconst{rku{\isacharunderscore}{\kern0pt}ren}\ \isavar{g}\ \isavar{t}}%
}%
\SNIP{Hybrids-Paper-Statements:thm:rku-ren-fresh-0}{%
\isakeywordONE{thm}\isamarkupfalse%
\ rku{\isacharunderscore}{\kern0pt}ren{\isacharunderscore}{\kern0pt}fresh%
\isanewline%
}%
\SNIP{Hybrids-Paper-Statements:thm:rku-ren-fresh-1}{%
\isa{\isaconst{fresh}\ \isavar{n}\ {\isacharparenleft}{\kern0pt}\isaconst{rku{\isacharunderscore}{\kern0pt}ren}\ \isavar{f}\ \isavar{t}{\isacharparenright}{\kern0pt}\ {\isacharequal}{\kern0pt}\ \isaconst{fresh}\ \isavar{n}\ \isavar{t}}%
}%
\SNIP{Hybrids-Paper-Statements:thm:rku-ren-subf-0}{%
\isakeywordONE{thm}\isamarkupfalse%
\ rku{\isacharunderscore}{\kern0pt}ren{\isacharunderscore}{\kern0pt}subf%
\isanewline%
}%
\SNIP{Hybrids-Paper-Statements:thm:rku-ren-subf-1}{%
\isa{\isaconst{rku{\isacharunderscore}{\kern0pt}ren}\ \isavar{f}\ {\isacharparenleft}{\kern0pt}\isaconst{trm{\isacharunderscore}{\kern0pt}subf}\ \isavar{g}\ \isavar{t}{\isacharparenright}{\kern0pt}\ {\isacharequal}{\kern0pt}\ \isaconst{trm{\isacharunderscore}{\kern0pt}subf}\ {\isacharparenleft}{\kern0pt}{\isasymlambda}\isabound{i}{\isachardot}{\kern0pt}\ \isaconst{rku{\isacharunderscore}{\kern0pt}ren}\ \isavar{f}\ {\isacharparenleft}{\kern0pt}\isavar{g}\ \isabound{i}{\isacharparenright}{\kern0pt}{\isacharparenright}{\kern0pt}\ {\isacharparenleft}{\kern0pt}\isaconst{rku{\isacharunderscore}{\kern0pt}ren}\ \isavar{f}\ \isavar{t}{\isacharparenright}{\kern0pt}}%
}%
\SNIP{Hybrids-Paper-Statements:thm:rku-subl-subf-0}{%
\isakeywordONE{thm}\isamarkupfalse%
\ rku{\isacharunderscore}{\kern0pt}subl{\isacharunderscore}{\kern0pt}subf%
\isanewline%
}%
\SNIP{Hybrids-Paper-Statements:thm:rku-subl-subf-1}{%
\isa{\isaconst{trm{\isacharunderscore}{\kern0pt}subl}\ \isavar{M}\ \isavar{t}\ {\isacharequal}{\kern0pt}\ \isaconst{trm{\isacharunderscore}{\kern0pt}subf}\ {\isacharparenleft}{\kern0pt}\isaconst{rku{\isacharunderscore}{\kern0pt}slf}\ \isavar{M}{\isacharparenright}{\kern0pt}\ \isavar{t}}%
}%
\SNIP{Hybrids-Paper-Statements:thm:rsxA-no2-0}{%
\isakeywordONE{thm}\isamarkupfalse%
\ rsxA{\isacharunderscore}{\kern0pt}no{\isadigit{2}}%
\isanewline%
}%
\SNIP{Hybrids-Paper-Statements:thm:rsxA-no2-1}{%
\isa{\isavar{x}\ {\isasymin}\ \isaconst{rsxA}\ {\isasymLongrightarrow}\ \isaconst{sfApp}\ {\isasymlangle}\isavar{x}{\isacharcomma}{\kern0pt}\isavar{x}{\isasymrangle}\ \isavar{j}\ {\isasymnoteq}\ \isaconst{Suc}\ {\isacharparenleft}{\kern0pt}\isaconst{Suc}\ {\isadigit{0}}{\isacharparenright}{\kern0pt}}%
}%
\SNIP{Hybrids-Paper-Statements:thm:rsxB-no1-0}{%
\isakeywordONE{thm}\isamarkupfalse%
\ rsxB{\isacharunderscore}{\kern0pt}no{\isadigit{1}}%
\isanewline%
}%
\SNIP{Hybrids-Paper-Statements:thm:rsxB-no1-1}{%
\isa{\isavar{x}\ {\isasymin}\ \isaconst{rsxB}\ {\isasymLongrightarrow}\ \isaconst{sfApp}\ {\isasymlangle}\isavar{x}{\isacharcomma}{\kern0pt}\isavar{x}{\isasymrangle}\ \isavar{j}\ {\isasymnoteq}\ \isaconst{Suc}\ {\isadigit{0}}}%
}%
\SNIP{Hybrids-Paper-Statements:thm:sfApp-iff-sfde-0}{%
\isakeywordONE{thm}\isamarkupfalse%
\ sfApp{\isacharunderscore}{\kern0pt}iff{\isacharunderscore}{\kern0pt}sfde%
\isanewline%
}%
\SNIP{Hybrids-Paper-Statements:thm:sfApp-iff-sfde-1}{%
\isa{\isaconst{sfde}\ \isaconst{sfApp}\ {\isasymlangle}{\isasymlbrace}\isavar{f}{\isasymrbrace}{\isacharcomma}{\kern0pt}\isavar{a}{\isasymrangle}\ \isavar{r}\ {\isacharequal}{\kern0pt}\ \isaconst{sfide}\ \isavar{f}\ \isavar{a}\ \isavar{r}}%
}%
\SNIP{Hybrids-Paper-Statements:thm:sfApp-mono-0}{%
\isakeywordONE{thm}\isamarkupfalse%
\ sfApp{\isacharunderscore}{\kern0pt}mono%
\isanewline%
}%
\SNIP{Hybrids-Paper-Statements:thm:sfApp-mono-1}{%
\isa{{\isasymlbrakk}\isaconst{sfApp}\ \isavar{fx}\ \isavar{ys}\ {\isacharequal}{\kern0pt}\ \isaconst{Suc}\ \isavar{r}{\isacharsemicolon}{\kern0pt}\ \isavar{ys}\ {\isasymle}\ \isavar{ys{\isacharprime}{\kern0pt}}{\isasymrbrakk}\ {\isasymLongrightarrow}\ \isaconst{sfApp}\ \isavar{fx}\ \isavar{ys{\isacharprime}{\kern0pt}}\ {\isacharequal}{\kern0pt}\ \isaconst{Suc}\ \isavar{r}}%
}%
\SNIP{Hybrids-Paper-Statements:thm:sfdomp-def-0}{%
\isakeywordONE{thm}\isamarkupfalse%
\ sfdomp{\isacharunderscore}{\kern0pt}def%
\isanewline%
}%
\SNIP{Hybrids-Paper-Statements:thm:sfdomp-def-1}{%
\isa{\isaconst{sfdomp}\ \isavar{f}\ \isavar{x}\ {\isasymequiv}\ {\isasymexists}\isabound{y}{\isachardot}{\kern0pt}\ \isavar{f}\ \isavar{x}\ \isabound{y}\ {\isasymnoteq}\ {\isadigit{0}}}%
}%
\SNIP{Hybrids-Paper-Statements:thm:spnp-def-0}{%
\isakeywordONE{thm}\isamarkupfalse%
\ spnp{\isacharunderscore}{\kern0pt}def%
\isanewline%
}%
\SNIP{Hybrids-Paper-Statements:thm:spnp-def-1}{%
\isa{\isaconst{spnp}\ \isavar{sf}\ \isavar{np}\ {\isasymequiv}\ \isaconst{n{\isadigit{2}}pr}\ \isavar{sf}\ {\isasymand}\ {\isacharparenleft}{\kern0pt}{\isasymforall}\isabound{x}{\isachardot}{\kern0pt}\ \isaconst{sfde}\ \isavar{sf}\ \isabound{x}\ {\isasymlbrace}\isavar{np}\ \isabound{x}{\isasymrbrace}{\isacharparenright}{\kern0pt}}%
}%
\SNIP{Hybrids-Paper-Statements:thm:subf-equivI-0}{%
\isakeywordONE{thm}\isamarkupfalse%
\ subf{\isacharunderscore}{\kern0pt}equivI%
\isanewline%
}%
\SNIP{Hybrids-Paper-Statements:thm:subf-equivI-1}{%
\isa{{\isacharparenleft}{\kern0pt}{\isasymAnd}\isabound{i}{\isachardot}{\kern0pt}\ \isaconst{free}\ \isabound{i}\ \isavar{t}\ {\isasymLongrightarrow}\ \isavar{f}\ \isabound{i}\ {\isacharequal}{\kern0pt}\ \isavar{g}\ \isabound{i}{\isacharparenright}{\kern0pt}\ {\isasymLongrightarrow}\ \isaconst{subf{\isacharunderscore}{\kern0pt}equiv}\ \isavar{f}\ \isavar{g}\ \isavar{t}}%
}%
\SNIP{Hybrids-Paper-Statements:thm:subf-sub1-update-0}{%
\isakeywordONE{thm}\isamarkupfalse%
\ subf{\isacharunderscore}{\kern0pt}sub{\isadigit{1}}{\isacharunderscore}{\kern0pt}update%
\isanewline%
}%
\SNIP{Hybrids-Paper-Statements:thm:subf-sub1-update-1}{%
\isa{\isavar{f}\ {\isasymdownharpoonleft}\ {\isacharbrackleft}{\kern0pt}\isavar{v}{\isasymZpinj}\isavar{s}{\isacharbrackright}{\kern0pt}\isavar{t}\ {\isacharequal}{\kern0pt}\ \isavar{f}{\isacharparenleft}{\kern0pt}\isavar{v}\ {\isacharcolon}{\kern0pt}{\isacharequal}{\kern0pt}\ \isavar{f}\ {\isasymdownharpoonleft}\ \isaconst{to{\isacharunderscore}{\kern0pt}trm}\ \isavar{s}{\isacharparenright}{\kern0pt}\ {\isasymdownharpoonleft}\ \isavar{t}}%
}%
\SNIP{Hybrids-Paper-Statements:context:prf-derives-0}{%
\isakeywordONE{context}\isamarkupfalse%
\ prf{\isacharunderscore}{\kern0pt}derives%
}%
\SNIP{Hybrids-Paper-Statements:thm:entails-derivesI-0}{%
\isakeywordONE{thm}\isamarkupfalse%
\ entails{\isacharunderscore}{\kern0pt}derivesI%
\isanewline%
}%
\SNIP{Hybrids-Paper-Statements:thm:entails-derivesI-1}{%
\isa{{\isasymlbrakk}\isaconst{valid}\ \isavar{P}{\isacharsemicolon}{\kern0pt}\ \isavar{P}\ {\isasymD}{\isasymlbrakk}\isavar{{\isasymGamma}}\ {\isasymturnstile}\ \isavar{c}{\isasymrbrakk}{\isasymrbrakk}\ {\isasymLongrightarrow}\ \isavar{{\isasymGamma}}\ {\isasymturnstile}\ \isavar{c}}%
}%
\SNIP{Hybrids-Paper-Statements:thm:entails-provesI-0}{%
\isakeywordONE{thm}\isamarkupfalse%
\ entails{\isacharunderscore}{\kern0pt}provesI%
\isanewline%
}%
\SNIP{Hybrids-Paper-Statements:thm:entails-provesI-1}{%
\isa{\isavar{P}\ {\isasymP}{\isasymlbrakk}\isavar{{\isasymGamma}}\ {\isasymturnstile}\ \isavar{c}{\isasymrbrakk}\ {\isasymLongrightarrow}\ \isavar{{\isasymGamma}}\ {\isasymturnstile}\ \isavar{c}}%
}%
\SNIP{Hybrids-Paper-Statements:context:rga-syntax+7-0}{%
\isakeywordONE{context}\isamarkupfalse%
\ rga{\isacharunderscore}{\kern0pt}syntax%
}%
\SNIP{Hybrids-Paper-Statements:thm:gmk-bs-and-0}{%
\isakeywordONE{thm}\isamarkupfalse%
\ gmk{\isacharunderscore}{\kern0pt}bs{\isacharunderscore}{\kern0pt}and%
\isanewline%
}%
\SNIP{Hybrids-Paper-Statements:thm:gmk-bs-and-1}{%
\isa{\isaconst{bsub}\ \isavar{a}\ {\isacharparenleft}{\kern0pt}\isavar{s}\ \isactrlbold {\isasymand}\ \isavar{t}{\isacharparenright}{\kern0pt}\ {\isacharequal}{\kern0pt}\ \isaconst{bsub}\ \isavar{a}\ \isavar{s}\ \isactrlbold {\isasymand}\ \isaconst{bsub}\ \isavar{a}\ \isavar{t}}%
}%
\SNIP{Hybrids-Paper-Statements:thm:gmk-bs-cmVal-0}{%
\isakeywordONE{thm}\isamarkupfalse%
\ gmk{\isacharunderscore}{\kern0pt}bs{\isacharunderscore}{\kern0pt}cmVal%
\isanewline%
}%
\SNIP{Hybrids-Paper-Statements:thm:gmk-bs-cmVal-1}{%
\isa{\isaconst{bsub}\ \isavar{a}\ {\isacharparenleft}{\kern0pt}\isaconst{rga{\isachardot}{\kern0pt}cmVal}\ \isavar{c}\ \isavar{n}{\isacharparenright}{\kern0pt}\ {\isacharequal}{\kern0pt}\ \isaconst{rga{\isachardot}{\kern0pt}cmVal}\ {\isacharparenleft}{\kern0pt}\isaconst{bsub}\ \isavar{a}\ \isavar{c}{\isacharparenright}{\kern0pt}\ {\isacharparenleft}{\kern0pt}\isaconst{bsub}\ \isavar{a}\ \isavar{n}{\isacharparenright}{\kern0pt}}%
}%
\SNIP{Hybrids-Paper-Statements:thm:gsig-wftx-0}{%
\isakeywordONE{thm}\isamarkupfalse%
\ gsig{\isacharunderscore}{\kern0pt}wftx%
\isanewline%
}%
\SNIP{Hybrids-Paper-Statements:thm:gsig-wftx-1}{%
\isa{\isaconst{gsig}\ {\isacharparenleft}{\kern0pt}\isaconst{wftx}\ \isavar{E}{\isacharparenright}{\kern0pt}\ {\isacharparenleft}{\kern0pt}\isaconst{hstepx}\ \isavar{E}{\isacharparenright}{\kern0pt}}%
}%
\SNIP{Hybrids-Paper-Statements:thm:hsx-beta-0}{%
\isakeywordONE{thm}\isamarkupfalse%
\ hsx{\isacharunderscore}{\kern0pt}beta%
\isanewline%
}%
\SNIP{Hybrids-Paper-Statements:thm:hsx-beta-1}{%
\isa{\isaconst{wftx}\ \isavar{E}\ \isavar{t}\ {\isasymLongrightarrow}\ \isaconst{hstepx}\ \isavar{E}\ {\isacharparenleft}{\kern0pt}{\isacharparenleft}{\kern0pt}\isactrlbold {\isasymlambda}\isavar{b}{\isacharparenright}{\kern0pt}\ \isactrlbold {\isasymcdot}\ \isavar{t}{\isacharparenright}{\kern0pt}\ {\isacharparenleft}{\kern0pt}\isaconst{bsub}\ \isavar{t}\ \isavar{b}{\isacharparenright}{\kern0pt}}%
}%
\SNIP{Hybrids-Paper-Statements:thm:rim-hyp-def-0}{%
\isakeywordONE{thm}\isamarkupfalse%
\ rim{\isacharunderscore}{\kern0pt}hyp{\isacharunderscore}{\kern0pt}def%
\isanewline%
}%
\SNIP{Hybrids-Paper-Statements:thm:rim-hyp-def-1}{%
\isa{\isaconst{rim{\isacharunderscore}{\kern0pt}hyp}\ \isavar{imp}\ \isavar{A}\ \isavar{{\isasymtau}}\ \isavar{{\isasymrho}}\ \isavar{x}\ \isavar{x{\isacharprime}{\kern0pt}}\ \isavar{w}\ {\isasymequiv}\ if\ \isaconst{gmk{\isacharunderscore}{\kern0pt}pos}\ \isavar{A}\ then\ \isaconst{gmk{\isacharunderscore}{\kern0pt}mat}\ \isavar{A}\ \isavar{{\isasymtau}}\ \isavar{{\isasymrho}}\ \isavar{x}\ \isavar{x{\isacharprime}{\kern0pt}}\ \isavar{w}\ else\ \isaconst{rim{\isacharunderscore}{\kern0pt}per}\ \isavar{imp}\ \isavar{A}\ \isavar{{\isasymtau}}\ \isavar{{\isasymrho}}\ \isavar{x}\ \isavar{x{\isacharprime}{\kern0pt}}}%
}%
\SNIP{Hybrids-Paper-Statements:thm:rim-hyp-subf-0}{%
\isakeywordONE{thm}\isamarkupfalse%
\ rim{\isacharunderscore}{\kern0pt}hyp{\isacharunderscore}{\kern0pt}subf%
\isanewline%
}%
\SNIP{Hybrids-Paper-Statements:thm:rim-hyp-subf-1}{%
\isa{\isaconst{rim{\isacharunderscore}{\kern0pt}impS}\ \isavar{imp}\ {\isasymLongrightarrow}\ \isavar{g}\ {\isasymdownharpoonleft}\ \isaconst{rim{\isacharunderscore}{\kern0pt}hyp}\ \isavar{imp}\ \isavar{X}\ \isavar{{\isasymtau}}\ \isavar{{\isasymrho}}\ \isavar{x}\ \isavar{x{\isacharprime}{\kern0pt}}\ \isavar{w}\ {\isacharequal}{\kern0pt}\ \isaconst{rim{\isacharunderscore}{\kern0pt}hyp}\ \isavar{imp}\ \isavar{X}\ \isavar{{\isasymtau}}\ {\isacharparenleft}{\kern0pt}\isaconst{map}\ {\isacharparenleft}{\kern0pt}{\isacharparenleft}{\kern0pt}{\isasymdownharpoonleft}{\isacharparenright}{\kern0pt}\ \isavar{g}{\isacharparenright}{\kern0pt}\ \isavar{{\isasymrho}}{\isacharparenright}{\kern0pt}\ {\isacharparenleft}{\kern0pt}\isavar{g}\ {\isasymdownharpoonleft}\ \isavar{x}{\isacharparenright}{\kern0pt}\ {\isacharparenleft}{\kern0pt}\isavar{g}\ {\isasymdownharpoonleft}\ \isavar{x{\isacharprime}{\kern0pt}}{\isacharparenright}{\kern0pt}\ {\isacharparenleft}{\kern0pt}\isavar{g}\ {\isasymdownharpoonleft}\ \isavar{w}{\isacharparenright}{\kern0pt}}%
}%
\SNIP{Hybrids-Paper-Statements:context:sri-sound+4-0}{%
\isakeywordONE{context}\isamarkupfalse%
\ sri{\isacharunderscore}{\kern0pt}sound%
}%
\SNIP{Hybrids-Paper-Statements:thm:grk-cfix-F-not-derivable-0}{%
\isakeywordONE{thm}\isamarkupfalse%
\ grk{\isacharunderscore}{\kern0pt}cfix{\isacharunderscore}{\kern0pt}F{\isacharunderscore}{\kern0pt}not{\isacharunderscore}{\kern0pt}derivable%
\isanewline%
}%
\SNIP{Hybrids-Paper-Statements:thm:grk-cfix-F-not-derivable-1}{%
\isa{{\isasymlbrakk}\isavar{k}\ {\isasymin}\ \isafree{E}{\isacharsemicolon}{\kern0pt}\ {\isadigit{0}}\ {\isacharless}{\kern0pt}\ \isafree{ar}\ \isavar{k}{\isasymrbrakk}\ {\isasymLongrightarrow}\ {\isasymnot}\ {\isasymemptyset}\ {\isasymturnstile}\ \isaconst{sri{\isacharunderscore}{\kern0pt}F}\ \isavar{k}\ {\isacharparenleft}{\kern0pt}\isaconst{replicate}\ {\isacharparenleft}{\kern0pt}\isafree{ar}\ \isavar{k}{\isacharparenright}{\kern0pt}\ {\isacharparenleft}{\kern0pt}\isaconst{grk{\isacharunderscore}{\kern0pt}cfix}\ \isavar{k}{\isacharparenright}{\kern0pt}{\isacharparenright}{\kern0pt}\ \isavar{b}}%
}%
\SNIP{Hybrids-Paper-Statements:thm:grk-rk-exq-wit-0}{%
\isakeywordONE{thm}\isamarkupfalse%
\ grk{\isacharunderscore}{\kern0pt}rk{\isacharunderscore}{\kern0pt}exq{\isacharunderscore}{\kern0pt}wit%
\isanewline%
}%
\SNIP{Hybrids-Paper-Statements:thm:grk-rk-exq-wit-1}{%
\isa{{\isasymemptyset}\ {\isasymturnstile}\ \isaconst{exq}\ \isavar{D}\ {\isasymLongrightarrow}\ {\isasymexists}\isabound{n}{\isachardot}{\kern0pt}\ {\isasymemptyset}\ {\isasymturnstile}\ \isaconst{bsub}\ {\isacharparenleft}{\kern0pt}\isactrlbold n\isabound{n}{\isacharparenright}{\kern0pt}\ \isavar{D}}%
}%
\SNIP{Hybrids-Paper-Statements:thm:grk-rk-num-eq-0}{%
\isakeywordONE{thm}\isamarkupfalse%
\ grk{\isacharunderscore}{\kern0pt}rk{\isacharunderscore}{\kern0pt}num{\isacharunderscore}{\kern0pt}eq%
\isanewline%
}%
\SNIP{Hybrids-Paper-Statements:thm:grk-rk-num-eq-1}{%
\isa{{\isasymemptyset}\ {\isasymturnstile}\ \isactrlbold n\isavar{a}\ \isactrlbold {\isacharequal}{\kern0pt}\ \isactrlbold n\isavar{b}\ {\isasymLongrightarrow}\ \isavar{a}\ {\isacharequal}{\kern0pt}\ \isavar{b}}%
}%
\SNIP{Hybrids-Paper-Statements:thm:sri-cert-only-0}{%
\isakeywordONE{thm}\isamarkupfalse%
\ sri{\isacharunderscore}{\kern0pt}cert{\isacharunderscore}{\kern0pt}only%
\isanewline%
}%
\SNIP{Hybrids-Paper-Statements:thm:sri-cert-only-1}{%
\isa{\isaconst{rkT}\ \isavar{s}\ \isavar{t}\ \isavar{r}\ {\isacharequal}{\kern0pt}\ \isaconst{rkoC}\ \isavar{s}\ \isavar{t}\ \isavar{r}}%
}%
\SNIP{Hybrids-Paper-Statements:thm:sri-cfix-F-not-derivable-0}{%
\isakeywordONE{thm}\isamarkupfalse%
\ sri{\isacharunderscore}{\kern0pt}cfix{\isacharunderscore}{\kern0pt}F{\isacharunderscore}{\kern0pt}not{\isacharunderscore}{\kern0pt}derivable%
\isanewline%
}%
\SNIP{Hybrids-Paper-Statements:thm:sri-cfix-F-not-derivable-1}{%
\isa{{\isasymlbrakk}\isavar{k}\ {\isasymin}\ \isafree{E}{\isacharsemicolon}{\kern0pt}\ \isafree{ar}\ \isavar{k}\ {\isacharequal}{\kern0pt}\ {\isadigit{1}}{\isasymrbrakk}\ {\isasymLongrightarrow}\ {\isasymnot}\ {\isasymemptyset}\ {\isasymturnstile}\ \isaconst{sri{\isacharunderscore}{\kern0pt}F}\ \isavar{k}\ {\isacharbrackleft}{\kern0pt}\isaconst{sri{\isacharunderscore}{\kern0pt}cfix}\ \isavar{k}{\isacharbrackright}{\kern0pt}\ \isavar{b}}%
}%
\SNIP{Hybrids-Paper-Statements:thm:sri-cfix-independent-0}{%
\isakeywordONE{thm}\isamarkupfalse%
\ sri{\isacharunderscore}{\kern0pt}cfix{\isacharunderscore}{\kern0pt}independent%
\isanewline%
}%
\SNIP{Hybrids-Paper-Statements:thm:sri-cfix-independent-1}{%
\isa{{\isasymlbrakk}\isavar{k}\ {\isasymin}\ \isafree{E}{\isacharsemicolon}{\kern0pt}\ \isafree{ar}\ \isavar{k}\ {\isacharequal}{\kern0pt}\ {\isadigit{1}}{\isasymrbrakk}\ {\isasymLongrightarrow}\ {\isasymnot}\ {\isasymemptyset}\ {\isasymturnstile}\ \isaconst{sri{\isacharunderscore}{\kern0pt}cfix}\ \isavar{k}\isasep\isanewline%
}%
\SNIP{Hybrids-Paper-Statements:thm:sri-cfix-independent-2}{%
{\isasymlbrakk}\isavar{k}\ {\isasymin}\ \isafree{E}{\isacharsemicolon}{\kern0pt}\ \isafree{ar}\ \isavar{k}\ {\isacharequal}{\kern0pt}\ {\isadigit{1}}{\isasymrbrakk}\ {\isasymLongrightarrow}\ {\isasymnot}\ {\isasymemptyset}\ {\isasymturnstile}\ \isactrlbold {\isasymnot}\isaconst{sri{\isacharunderscore}{\kern0pt}cfix}\ \isavar{k}}%
}%
\SNIP{Hybrids-Paper-Statements:thm:sri-num-vals-0}{%
\isakeywordONE{thm}\isamarkupfalse%
\ sri{\isacharunderscore}{\kern0pt}num{\isacharunderscore}{\kern0pt}vals%
\isanewline%
}%
\SNIP{Hybrids-Paper-Statements:thm:sri-num-vals-1}{%
\isa{\isaconst{list{\isacharunderscore}{\kern0pt}all{\isadigit{2}}}\ {\isacharparenleft}{\kern0pt}{\isasymlambda}\isabound{t}\ \isabound{n}{\isachardot}{\kern0pt}\ {\isasymexists}\isabound{s}{\isachardot}{\kern0pt}\ \isaconst{rkT}\ \isabound{s}\ \isabound{t}\ \isabound{n}{\isacharparenright}{\kern0pt}\ {\isacharparenleft}{\kern0pt}\isaconst{map}\ \isaconst{trm{\isacharunderscore}{\kern0pt}num}\ \isavar{ns}{\isacharparenright}{\kern0pt}\ \isavar{ns{\isacharprime}{\kern0pt}}\ {\isasymLongrightarrow}\ \isavar{ns{\isacharprime}{\kern0pt}}\ {\isacharequal}{\kern0pt}\ \isavar{ns}}%
}%
\SNIP{Hybrids-Paper-Statements:thm:sri-provable-true-0}{%
\isakeywordONE{thm}\isamarkupfalse%
\ sri{\isacharunderscore}{\kern0pt}provable{\isacharunderscore}{\kern0pt}true%
\isanewline%
}%
\SNIP{Hybrids-Paper-Statements:thm:sri-provable-true-1}{%
\isa{{\isasymemptyset}\ {\isasymturnstile}\ \isavar{c}\ {\isasymLongrightarrow}\ {\isasymexists}\isabound{s}{\isachardot}{\kern0pt}\ \isaconst{rkT}\ \isabound{s}\ \isavar{c}\ {\isasymlbrace}\isaconst{True}{\isasymrbrace}}%
}%
\SNIP{Hybrids-Paper-Statements:thm:grk-cfix-not-N-0}{%
\isakeywordONE{thm}\isamarkupfalse%
\ grk{\isacharunderscore}{\kern0pt}cfix{\isacharunderscore}{\kern0pt}not{\isacharunderscore}{\kern0pt}N%
\isanewline%
}%
\SNIP{Hybrids-Paper-Statements:thm:grk-cfix-not-N-1}{%
\isa{{\isasymlbrakk}\isavar{k}\ {\isasymin}\ \isafree{E}{\isacharsemicolon}{\kern0pt}\ {\isadigit{0}}\ {\isacharless}{\kern0pt}\ \isafree{ar}\ \isavar{k}{\isasymrbrakk}\ {\isasymLongrightarrow}\ {\isasymnot}\ {\isasymemptyset}\ {\isasymturnstile}\ \isaconst{grk{\isacharunderscore}{\kern0pt}cfix}\ \isavar{k}\ \isactrlbold N}%
}%
\SNIP{Hybrids-Paper-Statements:thm:sgm-halting-undecided-re-0}{%
\isakeywordONE{thm}\isamarkupfalse%
\ sgm{\isacharunderscore}{\kern0pt}halting{\isacharunderscore}{\kern0pt}undecided{\isacharunderscore}{\kern0pt}re%
\isanewline%
}%
\SNIP{Hybrids-Paper-Statements:thm:sgm-halting-undecided-re-1}{%
\isa{\isaconst{renp}\ {\isacharparenleft}{\kern0pt}{\isasymlambda}\isabound{x}{\isachardot}{\kern0pt}\ {\isasymemptyset}\ {\isasymturnstile}\ \isaconst{ouniv}\ \isabound{x}{\isacharparenright}{\kern0pt}\ {\isasymLongrightarrow}\ {\isasymexists}\isabound{x}{\isachardot}{\kern0pt}\ \isabound{x}\ {\isasymin}\ {\isacharminus}{\kern0pt}\ \isaconst{diagK}\ {\isasymand}\ {\isasymnot}\ {\isasymemptyset}\ {\isasymturnstile}\ \isactrlbold A\ \isactrlbold {\isasymcdot}\ \isaconst{ofam}\ \isabound{x}\ {\isasymand}\ {\isasymnot}\ {\isasymemptyset}\ {\isasymturnstile}\ \isactrlbold {\isasymnot}\isactrlbold A\ \isactrlbold {\isasymcdot}\ \isaconst{ofam}\ \isabound{x}}%
}%
\SNIP{Hybrids-Paper-Statements:context:grk-cod-0}{%
\isakeywordONE{context}\isamarkupfalse%
\ grk{\isacharunderscore}{\kern0pt}cod%
}%
\SNIP{Hybrids-Paper-Statements:thm:grk-gsig-rk-ok-0}{%
\isakeywordONE{thm}\isamarkupfalse%
\ grk{\isacharunderscore}{\kern0pt}gsig{\isacharunderscore}{\kern0pt}rk{\isacharunderscore}{\kern0pt}ok%
\isanewline%
}%
\SNIP{Hybrids-Paper-Statements:thm:grk-gsig-rk-ok-1}{%
\isa{\isaconst{gsig}\ {\isacharparenleft}{\kern0pt}\isaconst{sri{\isacharunderscore}{\kern0pt}ok}\ \isafree{E}\ \isavar{P}{\isacharparenright}{\kern0pt}\ \isaconst{hstep}}%
}%
\SNIP{Hybrids-Paper-Statements:thm:grk-ok-bsub-0}{%
\isakeywordONE{thm}\isamarkupfalse%
\ grk{\isacharunderscore}{\kern0pt}ok{\isacharunderscore}{\kern0pt}bsub%
\isanewline%
}%
\SNIP{Hybrids-Paper-Statements:thm:grk-ok-bsub-1}{%
\isa{{\isasymlbrakk}\isaconst{sri{\isacharunderscore}{\kern0pt}ok}\ \isafree{E}\ \isavar{P}\ \isavar{b}{\isacharsemicolon}{\kern0pt}\ \isaconst{sri{\isacharunderscore}{\kern0pt}ok}\ \isafree{E}\ \isavar{P}\ \isavar{u}{\isasymrbrakk}\ {\isasymLongrightarrow}\ \isaconst{sri{\isacharunderscore}{\kern0pt}ok}\ \isafree{E}\ \isavar{P}\ {\isacharparenleft}{\kern0pt}\isaconst{bsub}\ \isavar{u}\ \isavar{b}{\isacharparenright}{\kern0pt}}%
}%
\SNIP{Hybrids-Paper-Statements:thm:grk-ok-hstep-0}{%
\isakeywordONE{thm}\isamarkupfalse%
\ grk{\isacharunderscore}{\kern0pt}ok{\isacharunderscore}{\kern0pt}hstep%
\isanewline%
}%
\SNIP{Hybrids-Paper-Statements:thm:grk-ok-hstep-1}{%
\isa{{\isasymlbrakk}\isaconst{hstep}\ \isavar{c}\ \isavar{c{\isacharprime}{\kern0pt}}{\isacharsemicolon}{\kern0pt}\ \isaconst{sri{\isacharunderscore}{\kern0pt}ok}\ \isafree{E}\ \isavar{P}\ \isavar{c}{\isasymrbrakk}\ {\isasymLongrightarrow}\ \isaconst{sri{\isacharunderscore}{\kern0pt}ok}\ \isafree{E}\ \isavar{P}\ \isavar{c{\isacharprime}{\kern0pt}}}%
}%
\SNIP{Hybrids-Paper-Statements:thm:grk-ok-hstep-rev-0}{%
\isakeywordONE{thm}\isamarkupfalse%
\ grk{\isacharunderscore}{\kern0pt}ok{\isacharunderscore}{\kern0pt}hstep{\isacharunderscore}{\kern0pt}rev%
\isanewline%
}%
\SNIP{Hybrids-Paper-Statements:thm:grk-ok-hstep-rev-1}{%
\isa{{\isasymlbrakk}\isaconst{hstep}\ \isavar{c}\ \isavar{c{\isacharprime}{\kern0pt}}{\isacharsemicolon}{\kern0pt}\ \isaconst{sri{\isacharunderscore}{\kern0pt}ok}\ \isafree{E}\ \isavar{P}\ \isavar{c{\isacharprime}{\kern0pt}}{\isasymrbrakk}\ {\isasymLongrightarrow}\ \isaconst{sri{\isacharunderscore}{\kern0pt}ok}\ \isafree{E}\ \isavar{P}\ \isavar{c}}%
}%
\SNIP{Hybrids-Paper-Statements:thm:grk-ok-subf-0}{%
\isakeywordONE{thm}\isamarkupfalse%
\ grk{\isacharunderscore}{\kern0pt}ok{\isacharunderscore}{\kern0pt}subf%
\isanewline%
}%
\SNIP{Hybrids-Paper-Statements:thm:grk-ok-subf-1}{%
\isa{{\isasymlbrakk}\isaconst{sri{\isacharunderscore}{\kern0pt}ok}\ \isafree{E}\ \isavar{P}\ \isavar{t}{\isacharsemicolon}{\kern0pt}\ {\isasymAnd}\isabound{v}{\isachardot}{\kern0pt}\ \isaconst{sri{\isacharunderscore}{\kern0pt}ok}\ \isafree{E}\ \isavar{P}\ {\isacharparenleft}{\kern0pt}\isavar{f}\ \isabound{v}{\isacharparenright}{\kern0pt}{\isasymrbrakk}\ {\isasymLongrightarrow}\ \isaconst{sri{\isacharunderscore}{\kern0pt}ok}\ \isafree{E}\ \isavar{P}\ {\isacharparenleft}{\kern0pt}\isaconst{trm{\isacharunderscore}{\kern0pt}subf}\ \isavar{f}\ \isavar{t}{\isacharparenright}{\kern0pt}}%
}%
\SNIP{Hybrids-Paper-Statements:thm:grk-ok-subf-rev-0}{%
\isakeywordONE{thm}\isamarkupfalse%
\ grk{\isacharunderscore}{\kern0pt}ok{\isacharunderscore}{\kern0pt}subf{\isacharunderscore}{\kern0pt}rev%
\isanewline%
}%
\SNIP{Hybrids-Paper-Statements:thm:grk-ok-subf-rev-1}{%
\isa{\isaconst{sri{\isacharunderscore}{\kern0pt}ok}\ \isafree{E}\ \isavar{P}\ {\isacharparenleft}{\kern0pt}\isaconst{trm{\isacharunderscore}{\kern0pt}subf}\ \isavar{f}\ \isavar{t}{\isacharparenright}{\kern0pt}\ {\isasymLongrightarrow}\ \isaconst{sri{\isacharunderscore}{\kern0pt}ok}\ \isafree{E}\ \isavar{P}\ \isavar{t}}%
}%
\SNIP{Hybrids-Paper-Statements:context:gsem-sound-0}{%
\isakeywordONE{context}\isamarkupfalse%
\ gsem{\isacharunderscore}{\kern0pt}sound%
}%
\SNIP{Hybrids-Paper-Statements:thm:gs-omega-true-0}{%
\isakeywordONE{thm}\isamarkupfalse%
\ gs{\isacharunderscore}{\kern0pt}omega{\isacharunderscore}{\kern0pt}true%
\isanewline%
}%
\SNIP{Hybrids-Paper-Statements:thm:gs-omega-true-1}{%
\isa{{\isasymemptyset}\ {\isasymturnstile}\ \isavar{c}\ {\isasymLongrightarrow}\ \isaconst{omv}\ \isavar{c}\ {\isasymlbrace}\isaconst{True}{\isasymrbrace}}%
}%
\SNIP{Hybrids-Paper-Statements:context:gsem-0}{%
\isakeywordONE{context}\isamarkupfalse%
\ gsem%
}%
\SNIP{Hybrids-Paper-Statements:thm:gs-rga-step-0}{%
\isakeywordONE{thm}\isamarkupfalse%
\ gs{\isacharunderscore}{\kern0pt}rga{\isacharunderscore}{\kern0pt}step%
\isanewline%
}%
\SNIP{Hybrids-Paper-Statements:thm:gs-rga-step-1}{%
\isa{{\isasymlbrakk}\isaconst{gS{\isachardot}{\kern0pt}valid}\ \isavar{P{\isacharprime}{\kern0pt}}{\isacharsemicolon}{\kern0pt}\ \isavar{P{\isacharprime}{\kern0pt}}\ {\isasymD}{\isasymlbrakk}\isavar{H}\ {\isasymturnstile}\ \isavar{c}{\isasymrbrakk}{\isacharsemicolon}{\kern0pt}\ {\isasymAnd}\isabound{H}\ \isabound{c}{\isachardot}{\kern0pt}\ {\isasymlbrakk}\isavar{P{\isacharprime}{\kern0pt}}\ {\isasymC}{\isasymlbrakk}\isabound{H}\ {\isasymturnstile}\ \isabound{c}{\isasymrbrakk}{\isacharsemicolon}{\kern0pt}\ \isaconst{wfc}\ \isabound{H}{\isasymrbrakk}\ {\isasymLongrightarrow}\ \isaconst{gowsjt}\ \isabound{H}\ \isabound{c}{\isacharsemicolon}{\kern0pt}\ \isaconst{wfc}\ \isavar{H}{\isasymrbrakk}\ {\isasymLongrightarrow}\ \isaconst{gowsjt}\ \isavar{H}\ \isavar{c}}%
}%
\SNIP{Hybrids-Paper-Statements:thm:gwhev-gwosr-complete-0}{%
\isakeywordONE{thm}\isamarkupfalse%
\ gwhev{\isacharunderscore}{\kern0pt}gwosr{\isacharunderscore}{\kern0pt}complete%
\isanewline%
}%
\SNIP{Hybrids-Paper-Statements:thm:gwhev-gwosr-complete-1}{%
\isa{\isaconst{gwhev}\ \isavar{s}\ \isavar{t}\ \isavar{w}\ {\isasymLongrightarrow}\ \isaconst{wft}\ \isavar{t}\ {\isasymlongrightarrow}\ \isaconst{gwhev{\isacharunderscore}{\kern0pt}ok}\ \isavar{t}\ \isavar{w}\isasep\isanewline%
}%
\SNIP{Hybrids-Paper-Statements:thm:gwhev-gwosr-complete-2}{%
\isaconst{gwosr}\ \isavar{s}\ \isavar{a}\ \isavar{r}\ {\isasymLongrightarrow}\ \isaconst{wft}\ \isavar{a}\ {\isasymlongrightarrow}\ {\isasymemptyset}\ {\isasymturnstile}\ \isavar{a}\ \isactrlbold {\isacharequal}{\kern0pt}\ \isactrlbold n\isavar{r}}%
}%
\SNIP{Hybrids-Paper-Statements:context:wellorder-0}{%
\isakeywordONE{context}\isamarkupfalse%
\ wellorder%
}%
\SNIP{Hybrids-Paper-Statements:thm:less-induct-0}{%
\isakeywordONE{thm}\isamarkupfalse%
\ less{\isacharunderscore}{\kern0pt}induct%
\isanewline%
}%
\SNIP{Hybrids-Paper-Statements:thm:less-induct-1}{%
\isa{{\isacharparenleft}{\kern0pt}{\isasymAnd}\isabound{x}{\isachardot}{\kern0pt}\ {\isacharparenleft}{\kern0pt}{\isasymAnd}\isabound{y}{\isachardot}{\kern0pt}\ \isabound{y}\ {\isacharless}{\kern0pt}\ \isabound{x}\ {\isasymLongrightarrow}\ \isavar{P}\ \isabound{y}{\isacharparenright}{\kern0pt}\ {\isasymLongrightarrow}\ \isavar{P}\ \isabound{x}{\isacharparenright}{\kern0pt}\ {\isasymLongrightarrow}\ \isavar{P}\ \isavar{a}}%
}%
\SNIP{Hybrids-Paper-Statements:context:oga+5-0}{%
\isakeywordONE{context}\isamarkupfalse%
\ oga%
}%
\SNIP{Hybrids-Paper-Statements:thm:ofam-decided-0}{%
\isakeywordONE{thm}\isamarkupfalse%
\ ofam{\isacharunderscore}{\kern0pt}decided%
\isanewline%
}%
\SNIP{Hybrids-Paper-Statements:thm:ofam-decided-1}{%
\isa{{\isasymemptyset}\ {\isasymturnstile}\ \isactrlbold A\ \isactrlbold {\isasymcdot}\ \isaconst{rga{\isachardot}{\kern0pt}ofam}\ \isavar{x}\ \isactrlbold B}%
}%
\SNIP{Hybrids-Paper-Statements:thm:ir-false-eqE+1-0}{%
\isakeywordONE{thm}\isamarkupfalse%
\ ir{\isacharunderscore}{\kern0pt}false{\isacharunderscore}{\kern0pt}eqE%
\isanewline%
}%
\SNIP{Hybrids-Paper-Statements:thm:ir-false-eqE+1-1}{%
\isa{\isavar{{\isasymGamma}}\ {\isasymturnstile}\ \isavar{a}\ \isactrlbold {\isacharequal}{\kern0pt}\ \isactrlbold n{\isadigit{0}}\ {\isasymLongrightarrow}\ \isavar{{\isasymGamma}}\ {\isasymturnstile}\ \isactrlbold {\isasymnot}\isavar{a}}%
}%
\SNIP{Hybrids-Paper-Statements:thm:ir-false-eqI+1-0}{%
\isakeywordONE{thm}\isamarkupfalse%
\ ir{\isacharunderscore}{\kern0pt}false{\isacharunderscore}{\kern0pt}eqI%
\isanewline%
}%
\SNIP{Hybrids-Paper-Statements:thm:ir-false-eqI+1-1}{%
\isa{\isavar{{\isasymGamma}}\ {\isasymturnstile}\ \isactrlbold {\isasymnot}\isavar{a}\ {\isasymLongrightarrow}\ \isavar{{\isasymGamma}}\ {\isasymturnstile}\ \isavar{a}\ \isactrlbold {\isacharequal}{\kern0pt}\ \isactrlbold n{\isadigit{0}}}%
}%
\SNIP{Hybrids-Paper-Statements:context:prf-ga-nat-zero-0}{%
\isakeywordONE{context}\isamarkupfalse%
\ prf{\isacharunderscore}{\kern0pt}ga{\isacharunderscore}{\kern0pt}nat{\isacharunderscore}{\kern0pt}zero%
}%
\SNIP{Hybrids-Paper-Statements:thm:pr-0-0}{%
\isakeywordONE{thm}\isamarkupfalse%
\ pr{\isacharunderscore}{\kern0pt}{\isadigit{0}}%
\isanewline%
}%
\SNIP{Hybrids-Paper-Statements:thm:pr-0-1}{%
\isa{\isavar{P}\ {\isasymD}{\isasymlbrakk}\isavar{{\isasymGamma}}\ {\isasymturnstile}\ \isactrlbold {\isadigit{0}}\ \isactrlbold N{\isasymrbrakk}}%
}%
\SNIP{Hybrids-Paper-Statements:context:rim-kit-0}{%
\isakeywordONE{context}\isamarkupfalse%
\ rim{\isacharunderscore}{\kern0pt}kit%
}%
\SNIP{Hybrids-Paper-Statements:thm:rim-cm-val-fun-0}{%
\isakeywordONE{thm}\isamarkupfalse%
\ rim{\isacharunderscore}{\kern0pt}cm{\isacharunderscore}{\kern0pt}val{\isacharunderscore}{\kern0pt}fun%
\isanewline%
}%
\SNIP{Hybrids-Paper-Statements:thm:rim-cm-val-fun-1}{%
\isa{{\isasymlbrakk}\isavar{{\isasymGamma}}\ {\isasymturnstile}\ \isavar{c}\ \isactrlbold N{\isacharsemicolon}{\kern0pt}\ \isavar{{\isasymGamma}}\ {\isasymturnstile}\ \isavar{v}\ \isactrlbold N{\isacharsemicolon}{\kern0pt}\ \isavar{{\isasymGamma}}\ {\isasymturnstile}\ \isavar{w}\ \isactrlbold N{\isacharsemicolon}{\kern0pt}\ \isavar{{\isasymGamma}}\ {\isasymturnstile}\ \isaconst{rga{\isachardot}{\kern0pt}cmVal}\ \isavar{c}\ \isavar{v}{\isacharsemicolon}{\kern0pt}\ \isavar{{\isasymGamma}}\ {\isasymturnstile}\ \isaconst{rga{\isachardot}{\kern0pt}cmVal}\ \isavar{c}\ \isavar{w}{\isasymrbrakk}\ {\isasymLongrightarrow}\ \isavar{{\isasymGamma}}\ {\isasymturnstile}\ \isavar{v}\ \isactrlbold {\isacharequal}{\kern0pt}\ \isavar{w}}%
}%
\SNIP{Hybrids-Paper-Statements:context:sri-host0+4-0}{%
\isakeywordONE{context}\isamarkupfalse%
\ sri{\isacharunderscore}{\kern0pt}host{\isadigit{0}}%
}%
\SNIP{Hybrids-Paper-Statements:thm:rkh-vcr-0}{%
\isakeywordONE{thm}\isamarkupfalse%
\ rkh{\isacharunderscore}{\kern0pt}vcr%
\isanewline%
}%
\SNIP{Hybrids-Paper-Statements:thm:rkh-vcr-1}{%
\isa{\isaconst{rkh}\ \isavar{L}\ \isavar{Kp}\ \isavar{s}\ \isavar{Xs}\ \isavar{w}\ {\isasymLongrightarrow}\ {\isasymforall}\isabound{Z}{\isachardot}{\kern0pt}\ \isaconst{sri{\isacharunderscore}{\kern0pt}vcr}\ \isavar{L}\ \isavar{Kp}\ \isavar{Xs}\ \isabound{Z}\ {\isasymlongrightarrow}\ {\isacharparenleft}{\kern0pt}{\isasymexists}\isabound{s{\isadigit{2}}}\ \isabound{w{\isadigit{2}}}{\isachardot}{\kern0pt}\ \isaconst{rkh}\ \isavar{L}\ \isavar{Kp}\ \isabound{s{\isadigit{2}}}\ \isabound{Z}\ \isabound{w{\isadigit{2}}}\ {\isasymand}\ \isaconst{sri{\isacharunderscore}{\kern0pt}hrel}\ \isavar{L}\ \isavar{Kp}\ \isavar{w}\ \isabound{w{\isadigit{2}}}{\isacharparenright}{\kern0pt}}%
}%
\SNIP{Hybrids-Paper-Statements:thm:rko-vcr-0}{%
\isakeywordONE{thm}\isamarkupfalse%
\ rko{\isacharunderscore}{\kern0pt}vcr%
\isanewline%
}%
\SNIP{Hybrids-Paper-Statements:thm:rko-vcr-1}{%
\isa{\isaconst{rko}\ \isavar{L}\ \isavar{Kp}\ \isavar{s}\ \isavar{Xs}\ \isavar{r}\ {\isasymLongrightarrow}\ {\isasymforall}\isabound{Z}{\isachardot}{\kern0pt}\ \isaconst{sri{\isacharunderscore}{\kern0pt}vcr}\ \isavar{L}\ \isavar{Kp}\ \isavar{Xs}\ \isabound{Z}\ {\isasymlongrightarrow}\ {\isacharparenleft}{\kern0pt}{\isasymexists}\isabound{s{\isadigit{2}}}{\isachardot}{\kern0pt}\ \isaconst{rko}\ \isavar{L}\ \isavar{Kp}\ \isabound{s{\isadigit{2}}}\ \isabound{Z}\ \isavar{r}{\isacharparenright}{\kern0pt}}%
}%
\SNIP{Hybrids-Paper-Statements:thm:rko-vcr-ex-0}{%
\isakeywordONE{thm}\isamarkupfalse%
\ rko{\isacharunderscore}{\kern0pt}vcr{\isacharunderscore}{\kern0pt}ex%
\isanewline%
}%
\SNIP{Hybrids-Paper-Statements:thm:rko-vcr-ex-1}{%
\isa{{\isasymlbrakk}\isaconst{rko}\ \isavar{L}\ \isavar{Kp}\ \isavar{s}\ \isavar{Xs}\ \isavar{r}{\isacharsemicolon}{\kern0pt}\ \isaconst{sri{\isacharunderscore}{\kern0pt}vcr}\ \isavar{L}\ \isavar{Kp}\ \isavar{Xs}\ \isavar{Z}{\isasymrbrakk}\ {\isasymLongrightarrow}\ {\isasymexists}\isabound{s{\isadigit{2}}}{\isachardot}{\kern0pt}\ \isaconst{rko}\ \isavar{L}\ \isavar{Kp}\ \isabound{s{\isadigit{2}}}\ \isavar{Z}\ \isavar{r}}%
}%
\SNIP{Hybrids-Paper-Statements:thm:sri-I-sound-0}{%
\isakeywordONE{thm}\isamarkupfalse%
\ sri{\isacharunderscore}{\kern0pt}I{\isacharunderscore}{\kern0pt}sound%
\isanewline%
}%
\SNIP{Hybrids-Paper-Statements:thm:sri-I-sound-1}{%
\isa{{\isasymlbrakk}\isavar{k}\ {\isasymin}\ \isafree{E}{\isacharsemicolon}{\kern0pt}\ \isaconst{length}\ \isavar{ts}\ {\isacharequal}{\kern0pt}\ \isafree{ar}\ \isavar{k}{\isacharsemicolon}{\kern0pt}\ \isaconst{wfcW}\ {\isacharparenleft}{\kern0pt}\isaconst{wftx}\ \isafree{E}{\isacharparenright}{\kern0pt}\ \isavar{{\isasymGamma}}{\isacharsemicolon}{\kern0pt}\ {\isasymforall}\isabound{t}{\isasymin}\isaconst{set}\ \isavar{ts}{\isachardot}{\kern0pt}\ \isavar{{\isasymGamma}}\ {\isasymturnstile}\ \isabound{t}\ \isactrlbold N{\isacharsemicolon}{\kern0pt}\ {\isasymforall}\isabound{t}{\isasymin}\isaconst{set}\ \isavar{ts}{\isachardot}{\kern0pt}\ \isaconst{sri{\isacharunderscore}{\kern0pt}owsjt}\ \isavar{{\isasymGamma}}\ {\isacharparenleft}{\kern0pt}\isabound{t}\ \isactrlbold N{\isacharparenright}{\kern0pt}{\isacharsemicolon}{\kern0pt}\ \isafree{ante}\ \isavar{k}\ \isavar{ts}\ {\isasymtriangleright}\ \isavar{{\isasymGamma}}\ {\isasymturnstile}\ \isavar{b}{\isacharsemicolon}{\kern0pt}\ \isaconst{sri{\isacharunderscore}{\kern0pt}owsjt}\ {\isacharparenleft}{\kern0pt}\isafree{ante}\ \isavar{k}\ \isavar{ts}\ {\isasymtriangleright}\ \isavar{{\isasymGamma}}{\isacharparenright}{\kern0pt}\ \isavar{b}{\isasymrbrakk}\ {\isasymLongrightarrow}\ \isaconst{sri{\isacharunderscore}{\kern0pt}owsjt}\ \isavar{{\isasymGamma}}\ {\isacharparenleft}{\kern0pt}\isaconst{sri{\isacharunderscore}{\kern0pt}F}\ \isavar{k}\ \isavar{ts}\ \isavar{b}{\isacharparenright}{\kern0pt}}%
}%
\SNIP{Hybrids-Paper-Statements:thm:sri-I-step-0}{%
\isakeywordONE{thm}\isamarkupfalse%
\ sri{\isacharunderscore}{\kern0pt}I{\isacharunderscore}{\kern0pt}step%
\isanewline%
}%
\SNIP{Hybrids-Paper-Statements:thm:sri-I-step-1}{%
\isa{{\isasymlbrakk}\isaconst{kS{\isachardot}{\kern0pt}valid}\ \isavar{P{\isacharprime}{\kern0pt}}{\isacharsemicolon}{\kern0pt}\ \isaconst{sri{\isacharunderscore}{\kern0pt}I}\ \isavar{P{\isacharprime}{\kern0pt}}\ \isavar{H}\ \isavar{c}{\isacharsemicolon}{\kern0pt}\ {\isasymAnd}\isabound{H}\ \isabound{c}{\isachardot}{\kern0pt}\ {\isasymlbrakk}\isavar{P{\isacharprime}{\kern0pt}}\ {\isasymC}{\isasymlbrakk}\isabound{H}\ {\isasymturnstile}\ \isabound{c}{\isasymrbrakk}{\isacharsemicolon}{\kern0pt}\ \isaconst{wfcW}\ {\isacharparenleft}{\kern0pt}\isaconst{wftx}\ \isafree{E}{\isacharparenright}{\kern0pt}\ \isabound{H}{\isasymrbrakk}\ {\isasymLongrightarrow}\ \isaconst{sri{\isacharunderscore}{\kern0pt}owsjt}\ \isabound{H}\ \isabound{c}{\isacharsemicolon}{\kern0pt}\ \isaconst{wfcW}\ {\isacharparenleft}{\kern0pt}\isaconst{wftx}\ \isafree{E}{\isacharparenright}{\kern0pt}\ \isavar{H}{\isasymrbrakk}\ {\isasymLongrightarrow}\ \isaconst{sri{\isacharunderscore}{\kern0pt}owsjt}\ \isavar{H}\ \isavar{c}}%
}%
\SNIP{Hybrids-Paper-Statements:thm:sri-cfix-conditional-0}{%
\isakeywordONE{thm}\isamarkupfalse%
\ sri{\isacharunderscore}{\kern0pt}cfix{\isacharunderscore}{\kern0pt}conditional%
\isanewline%
}%
\SNIP{Hybrids-Paper-Statements:thm:sri-cfix-conditional-1}{%
\isa{{\isasymlbrakk}\isavar{k}\ {\isasymin}\ \isafree{E}{\isacharsemicolon}{\kern0pt}\ \isafree{ar}\ \isavar{k}\ {\isacharequal}{\kern0pt}\ {\isadigit{1}}{\isacharsemicolon}{\kern0pt}\ {\isasymAnd}\isabound{t}{\isachardot}{\kern0pt}\ \isafree{ante}\ \isavar{k}\ {\isacharbrackleft}{\kern0pt}\isabound{t}{\isacharbrackright}{\kern0pt}\ {\isacharequal}{\kern0pt}\ \isabound{t}{\isasymrbrakk}\ {\isasymLongrightarrow}\ {\isacharbraceleft}{\kern0pt}{\isacharbar}{\kern0pt}\isaconst{sri{\isacharunderscore}{\kern0pt}cfix}\ \isavar{k}\ \isactrlbold N{\isacharbar}{\kern0pt}{\isacharbraceright}{\kern0pt}\ {\isasymturnstile}\ \isactrlbold {\isadigit{0}}\ \isactrlbold {\isacharequal}{\kern0pt}\ \isactrlbold n{\isadigit{1}}}%
}%
\SNIP{Hybrids-Paper-Statements:thm:sri-complete-0}{%
\isakeywordONE{thm}\isamarkupfalse%
\ sri{\isacharunderscore}{\kern0pt}complete%
\isanewline%
}%
\SNIP{Hybrids-Paper-Statements:thm:sri-complete-1}{%
\isa{\isaconst{rkh}\ \isavar{L}\ \isavar{Kp}\ \isavar{s}\ \isavar{t}\ \isavar{w}\ {\isasymLongrightarrow}\ \isaconst{wftx}\ \isafree{E}\ \isavar{t}\ {\isasymlongrightarrow}\ \isaconst{sri{\isacharunderscore}{\kern0pt}hok}\ \isavar{t}\ \isavar{w}\isasep\isanewline%
}%
\SNIP{Hybrids-Paper-Statements:thm:sri-complete-2}{%
\isaconst{rko}\ \isavar{L}\ \isavar{Kp}\ \isavar{s}\ \isavar{a}\ \isavar{r}\ {\isasymLongrightarrow}\ \isaconst{wftx}\ \isafree{E}\ \isavar{a}\ {\isasymlongrightarrow}\ {\isasymemptyset}\ {\isasymturnstile}\ \isavar{a}\ \isactrlbold {\isacharequal}{\kern0pt}\ \isactrlbold n\isavar{r}}%
}%
\SNIP{Hybrids-Paper-Statements:thm:sri-complete-val-0}{%
\isakeywordONE{thm}\isamarkupfalse%
\ sri{\isacharunderscore}{\kern0pt}complete{\isacharunderscore}{\kern0pt}val%
\isanewline%
}%
\SNIP{Hybrids-Paper-Statements:thm:sri-complete-val-1}{%
\isa{{\isasymlbrakk}\isaconst{rko}\ \isavar{L}\ \isavar{Kp}\ \isavar{s}\ \isavar{a}\ \isavar{r}{\isacharsemicolon}{\kern0pt}\ \isaconst{wftx}\ \isafree{E}\ \isavar{a}{\isasymrbrakk}\ {\isasymLongrightarrow}\ {\isasymemptyset}\ {\isasymturnstile}\ \isavar{a}\ \isactrlbold {\isacharequal}{\kern0pt}\ \isactrlbold n\isavar{r}}%
}%
\SNIP{Hybrids-Paper-Statements:thm:sri-cong-ante-0}{%
\isakeywordONE{thm}\isamarkupfalse%
\ sri{\isacharunderscore}{\kern0pt}cong{\isacharunderscore}{\kern0pt}ante%
\isanewline%
}%
\SNIP{Hybrids-Paper-Statements:thm:sri-cong-ante-1}{%
\isa{{\isasymlbrakk}\isavar{k}\ {\isasymin}\ \isafree{E}{\isacharsemicolon}{\kern0pt}\ \isaconst{length}\ \isavar{ts}\ {\isacharequal}{\kern0pt}\ \isafree{ar}\ \isavar{k}{\isacharsemicolon}{\kern0pt}\ \isaconst{length}\ \isavar{ns}\ {\isacharequal}{\kern0pt}\ \isafree{ar}\ \isavar{k}{\isacharsemicolon}{\kern0pt}\ {\isasymforall}\isabound{t}{\isasymin}\isaconst{set}\ \isavar{ts}{\isachardot}{\kern0pt}\ \isaconst{wftx}\ \isafree{E}\ \isabound{t}{\isacharsemicolon}{\kern0pt}\ {\isasymforall}\isabound{i}{\isacharless}{\kern0pt}\isafree{ar}\ \isavar{k}{\isachardot}{\kern0pt}\ {\isasymexists}\isabound{s}{\isachardot}{\kern0pt}\ \isaconst{rko}\ \isavar{L}\ \isavar{Kp}\ \isabound{s}\ {\isacharparenleft}{\kern0pt}\isavar{ts}\ {\isacharbang}{\kern0pt}\ \isabound{i}{\isacharparenright}{\kern0pt}\ {\isacharparenleft}{\kern0pt}\isavar{ns}\ {\isacharbang}{\kern0pt}\ \isabound{i}{\isacharparenright}{\kern0pt}{\isasymrbrakk}\ {\isasymLongrightarrow}\ {\isacharparenleft}{\kern0pt}{\isasymexists}\isabound{s}{\isachardot}{\kern0pt}\ \isaconst{rko}\ \isavar{L}\ \isavar{Kp}\ \isabound{s}\ {\isacharparenleft}{\kern0pt}\isafree{ante}\ \isavar{k}\ \isavar{ts}{\isacharparenright}{\kern0pt}\ {\isasymlbrace}\isaconst{True}{\isasymrbrace}{\isacharparenright}{\kern0pt}\ {\isacharequal}{\kern0pt}\ {\isacharparenleft}{\kern0pt}{\isasymexists}\isabound{s}{\isachardot}{\kern0pt}\ \isaconst{rko}\ \isavar{L}\ \isavar{Kp}\ \isabound{s}\ {\isacharparenleft}{\kern0pt}\isafree{ante}\ \isavar{k}\ {\isacharparenleft}{\kern0pt}\isaconst{map}\ \isaconst{trm{\isacharunderscore}{\kern0pt}num}\ \isavar{ns}{\isacharparenright}{\kern0pt}{\isacharparenright}{\kern0pt}\ {\isasymlbrace}\isaconst{True}{\isasymrbrace}{\isacharparenright}{\kern0pt}}%
}%
\SNIP{Hybrids-Paper-Statements:thm:sri-cong-ante-gen-0}{%
\isakeywordONE{thm}\isamarkupfalse%
\ sri{\isacharunderscore}{\kern0pt}cong{\isacharunderscore}{\kern0pt}ante{\isacharunderscore}{\kern0pt}gen%
\isanewline%
}%
\SNIP{Hybrids-Paper-Statements:thm:sri-cong-ante-gen-1}{%
\isa{{\isasymlbrakk}\isavar{k}\ {\isasymin}\ \isafree{E}{\isacharsemicolon}{\kern0pt}\ \isaconst{length}\ \isavar{ts}\ {\isacharequal}{\kern0pt}\ \isafree{ar}\ \isavar{k}{\isacharsemicolon}{\kern0pt}\ \isaconst{length}\ \isavar{ts{\isacharprime}{\kern0pt}}\ {\isacharequal}{\kern0pt}\ \isafree{ar}\ \isavar{k}{\isacharsemicolon}{\kern0pt}\ {\isasymforall}\isabound{i}{\isacharless}{\kern0pt}\isafree{ar}\ \isavar{k}{\isachardot}{\kern0pt}\ \isaconst{sri{\isacharunderscore}{\kern0pt}vcr}\ \isavar{L}\ \isavar{Kp}\ {\isacharparenleft}{\kern0pt}\isavar{ts}\ {\isacharbang}{\kern0pt}\ \isabound{i}{\isacharparenright}{\kern0pt}\ {\isacharparenleft}{\kern0pt}\isavar{ts{\isacharprime}{\kern0pt}}\ {\isacharbang}{\kern0pt}\ \isabound{i}{\isacharparenright}{\kern0pt}{\isasymrbrakk}\ {\isasymLongrightarrow}\ \isaconst{sri{\isacharunderscore}{\kern0pt}vcr}\ \isavar{L}\ \isavar{Kp}\ {\isacharparenleft}{\kern0pt}\isafree{ante}\ \isavar{k}\ \isavar{ts}{\isacharparenright}{\kern0pt}\ {\isacharparenleft}{\kern0pt}\isafree{ante}\ \isavar{k}\ \isavar{ts{\isacharprime}{\kern0pt}}{\isacharparenright}{\kern0pt}}%
}%
\SNIP{Hybrids-Paper-Statements:thm:sri-derives-def0-0}{%
\isakeywordONE{thm}\isamarkupfalse%
\ sri{\isacharunderscore}{\kern0pt}derives{\isacharunderscore}{\kern0pt}def{\isadigit{0}}%
\isanewline%
}%
\SNIP{Hybrids-Paper-Statements:thm:sri-derives-def0-1}{%
\isa{\isaconst{sri{\isacharunderscore}{\kern0pt}derives}\ \isavar{P}\ \isavar{{\isasymGamma}}\ \isavar{c}\ {\isacharequal}{\kern0pt}\ {\isacharparenleft}{\kern0pt}\isavar{P}\ {\isasymD}{\isasymlbrakk}\isavar{{\isasymGamma}}\ {\isasymturnstile}\ \isavar{c}{\isasymrbrakk}\ {\isasymor}\ \isaconst{sri{\isacharunderscore}{\kern0pt}wrows}\ \isavar{P}\ \isavar{{\isasymGamma}}\ \isavar{c}\ {\isasymor}\ \isaconst{sri{\isacharunderscore}{\kern0pt}nind}\ \isavar{P}\ \isavar{{\isasymGamma}}\ \isavar{c}\ {\isasymor}\ \isaconst{sri{\isacharunderscore}{\kern0pt}I}\ \isavar{P}\ \isavar{{\isasymGamma}}\ \isavar{c}\ {\isasymor}\ \isaconst{sri{\isacharunderscore}{\kern0pt}E}\ \isavar{P}\ \isavar{{\isasymGamma}}\ \isavar{c}\ {\isasymor}\ \isafree{X}\ \isavar{P}\ \isavar{{\isasymGamma}}\ \isavar{c}{\isacharparenright}{\kern0pt}}%
}%
\SNIP{Hybrids-Paper-Statements:thm:sri-dx-step-0}{%
\isakeywordONE{thm}\isamarkupfalse%
\ sri{\isacharunderscore}{\kern0pt}dx{\isacharunderscore}{\kern0pt}step%
\isanewline%
}%
\SNIP{Hybrids-Paper-Statements:thm:sri-dx-step-1}{%
\isa{{\isasymlbrakk}\isaconst{kS{\isachardot}{\kern0pt}valid}\ \isavar{P{\isacharprime}{\kern0pt}}{\isacharsemicolon}{\kern0pt}\ \isaconst{sri{\isacharunderscore}{\kern0pt}dx}\ \isavar{P{\isacharprime}{\kern0pt}}\ \isavar{H}\ \isavar{c}{\isacharsemicolon}{\kern0pt}\ {\isasymAnd}\isabound{H}\ \isabound{c}{\isachardot}{\kern0pt}\ {\isasymlbrakk}\isavar{P{\isacharprime}{\kern0pt}}\ {\isasymC}{\isasymlbrakk}\isabound{H}\ {\isasymturnstile}\ \isabound{c}{\isasymrbrakk}{\isacharsemicolon}{\kern0pt}\ \isaconst{wfcW}\ {\isacharparenleft}{\kern0pt}\isaconst{wftx}\ \isafree{E}{\isacharparenright}{\kern0pt}\ \isabound{H}{\isasymrbrakk}\ {\isasymLongrightarrow}\ \isaconst{sri{\isacharunderscore}{\kern0pt}owsjt}\ \isabound{H}\ \isabound{c}{\isacharsemicolon}{\kern0pt}\ \isaconst{wfcW}\ {\isacharparenleft}{\kern0pt}\isaconst{wftx}\ \isafree{E}{\isacharparenright}{\kern0pt}\ \isavar{H}{\isasymrbrakk}\ {\isasymLongrightarrow}\ \isaconst{sri{\isacharunderscore}{\kern0pt}owsjt}\ \isavar{H}\ \isavar{c}}%
}%
\SNIP{Hybrids-Paper-Statements:thm:sri-hrel-IE-0}{%
\isakeywordONE{thm}\isamarkupfalse%
\ sri{\isacharunderscore}{\kern0pt}hrel{\isacharunderscore}{\kern0pt}IE%
\isanewline%
}%
\SNIP{Hybrids-Paper-Statements:thm:sri-hrel-IE-1}{%
\isa{{\isasymlbrakk}\isaconst{sri{\isacharunderscore}{\kern0pt}hrel}\ \isavar{L}\ \isavar{Kp}\ {\isacharparenleft}{\kern0pt}\isaconst{rkhI}\ \isavar{k}\ \isavar{ts}{\isacharparenright}{\kern0pt}\ \isavar{w{\isacharprime}{\kern0pt}}{\isacharsemicolon}{\kern0pt}\ {\isasymAnd}\isabound{ts{\isacharprime}{\kern0pt}}{\isachardot}{\kern0pt}\ {\isasymlbrakk}\isavar{w{\isacharprime}{\kern0pt}}\ {\isacharequal}{\kern0pt}\ \isaconst{rkhI}\ \isavar{k}\ \isabound{ts{\isacharprime}{\kern0pt}}{\isacharsemicolon}{\kern0pt}\ \isaconst{list{\isacharunderscore}{\kern0pt}all{\isadigit{2}}}\ {\isacharparenleft}{\kern0pt}\isaconst{sri{\isacharunderscore}{\kern0pt}vcr}\ \isavar{L}\ \isavar{Kp}{\isacharparenright}{\kern0pt}\ \isavar{ts}\ \isabound{ts{\isacharprime}{\kern0pt}}{\isasymrbrakk}\ {\isasymLongrightarrow}\ \isavar{thesis}{\isasymrbrakk}\ {\isasymLongrightarrow}\ \isavar{thesis}}%
}%
\SNIP{Hybrids-Paper-Statements:thm:sri-list-choice-0}{%
\isakeywordONE{thm}\isamarkupfalse%
\ sri{\isacharunderscore}{\kern0pt}list{\isacharunderscore}{\kern0pt}choice%
\isanewline%
}%
\SNIP{Hybrids-Paper-Statements:thm:sri-list-choice-1}{%
\isa{{\isasymforall}\isabound{t}{\isasymin}\isaconst{set}\ \isavar{ts}{\isachardot}{\kern0pt}\ {\isasymexists}\isabound{n}{\isachardot}{\kern0pt}\ \isavar{Q}\ \isabound{t}\ \isabound{n}\ {\isasymLongrightarrow}\ {\isasymexists}\isabound{ns}{\isachardot}{\kern0pt}\ \isaconst{list{\isacharunderscore}{\kern0pt}all{\isadigit{2}}}\ \isavar{Q}\ \isavar{ts}\ \isabound{ns}}%
}%
\SNIP{Hybrids-Paper-Statements:thm:sri-slot-vals-0}{%
\isakeywordONE{thm}\isamarkupfalse%
\ sri{\isacharunderscore}{\kern0pt}slot{\isacharunderscore}{\kern0pt}vals%
\isanewline%
}%
\SNIP{Hybrids-Paper-Statements:thm:sri-slot-vals-1}{%
\isa{{\isasymlbrakk}{\isasymforall}\isabound{t}{\isasymin}\isaconst{set}\ \isavar{ts}{\isachardot}{\kern0pt}\ \isaconst{sri{\isacharunderscore}{\kern0pt}owsjt}\ \isavar{{\isasymGamma}}\ {\isacharparenleft}{\kern0pt}\isabound{t}\ \isactrlbold N{\isacharparenright}{\kern0pt}{\isacharsemicolon}{\kern0pt}\ \isaconst{sri{\isacharunderscore}{\kern0pt}ws}\ \isavar{{\isasymsigma}}{\isacharsemicolon}{\kern0pt}\ \isaconst{sri{\isacharunderscore}{\kern0pt}whsat}\ \isavar{{\isasymsigma}}\ \isavar{{\isasymGamma}}{\isasymrbrakk}\ {\isasymLongrightarrow}\ {\isasymexists}\isabound{ns}{\isachardot}{\kern0pt}\ \isaconst{list{\isacharunderscore}{\kern0pt}all{\isadigit{2}}}\ {\isacharparenleft}{\kern0pt}{\isasymlambda}\isabound{t}\ \isabound{n}{\isachardot}{\kern0pt}\ {\isasymexists}\isabound{s}{\isachardot}{\kern0pt}\ \isaconst{rkT}\ \isabound{s}\ \isabound{t}\ \isabound{n}{\isacharparenright}{\kern0pt}\ {\isacharparenleft}{\kern0pt}\isaconst{map}\ {\isacharparenleft}{\kern0pt}{\isacharparenleft}{\kern0pt}{\isasymdownharpoonleft}{\isacharparenright}{\kern0pt}\ \isavar{{\isasymsigma}}{\isacharparenright}{\kern0pt}\ \isavar{ts}{\isacharparenright}{\kern0pt}\ \isabound{ns}}%
}%
\SNIP{Hybrids-Paper-Statements:thm:sri-vcr-swap-0}{%
\isakeywordONE{thm}\isamarkupfalse%
\ sri{\isacharunderscore}{\kern0pt}vcr{\isacharunderscore}{\kern0pt}swap%
\isanewline%
}%
\SNIP{Hybrids-Paper-Statements:thm:sri-vcr-swap-1}{%
\isa{{\isasymlbrakk}\isaconst{rko}\ \isavar{L}\ \isavar{Kp}\ \isavar{sx}\ \isavar{Xs}\ \isavar{n}{\isacharsemicolon}{\kern0pt}\ \isaconst{rko}\ \isavar{L}\ \isavar{Kp}\ \isavar{sy}\ \isavar{Ys}\ \isavar{n}{\isacharsemicolon}{\kern0pt}\ \isaconst{wftx}\ \isafree{E}\ \isavar{Xs}{\isacharsemicolon}{\kern0pt}\ \isaconst{wftx}\ \isafree{E}\ \isavar{Ys}{\isasymrbrakk}\ {\isasymLongrightarrow}\ \isaconst{sri{\isacharunderscore}{\kern0pt}vcr}\ \isavar{L}\ \isavar{Kp}\ \isavar{Xs}\ \isavar{Ys}}%
}%
\SNIP{Hybrids-Paper-Statements:thm:sri-vcr-transport-0}{%
\isakeywordONE{thm}\isamarkupfalse%
\ sri{\isacharunderscore}{\kern0pt}vcr{\isacharunderscore}{\kern0pt}transport%
\isanewline%
}%
\SNIP{Hybrids-Paper-Statements:thm:sri-vcr-transport-1}{%
\isa{{\isasymlbrakk}\isaconst{sri{\isacharunderscore}{\kern0pt}vcr}\ \isavar{L}\ \isavar{Kp}\ \isavar{A}\ \isavar{B}{\isacharsemicolon}{\kern0pt}\ \isavar{{\isasymGamma}}\ {\isasymturnstile}\ \isavar{A}{\isasymrbrakk}\ {\isasymLongrightarrow}\ \isavar{{\isasymGamma}}\ {\isasymturnstile}\ \isavar{B}}%
}%
\SNIP{Hybrids-Paper-Statements:thm:sri-vcrs-transport-0}{%
\isakeywordONE{thm}\isamarkupfalse%
\ sri{\isacharunderscore}{\kern0pt}vcrs{\isacharunderscore}{\kern0pt}transport%
\isanewline%
}%
\SNIP{Hybrids-Paper-Statements:thm:sri-vcrs-transport-1}{%
\isa{{\isasymlbrakk}\isaconst{sri{\isacharunderscore}{\kern0pt}vcrsd}\ \isavar{L}\ \isavar{Kp}\ {\isadigit{0}}\ \isavar{A}\ \isavar{B}{\isacharsemicolon}{\kern0pt}\ \isavar{{\isasymGamma}}\ {\isasymturnstile}\ \isavar{A}{\isasymrbrakk}\ {\isasymLongrightarrow}\ \isavar{{\isasymGamma}}\ {\isasymturnstile}\ \isavar{B}}%
}%
\SNIP{Hybrids-Paper-Statements:thm:sri-validU-iff-0}{%
\isakeywordONE{thm}\isamarkupfalse%
\ sri{\isacharunderscore}{\kern0pt}validU{\isacharunderscore}{\kern0pt}iff%
\isanewline%
}%
\SNIP{Hybrids-Paper-Statements:thm:sri-validU-iff-1}{%
\isa{\isaconst{prf{\isacharunderscore}{\kern0pt}derives{\isachardot}{\kern0pt}valid}\ \isaconst{sri{\isacharunderscore}{\kern0pt}derivesU}\ \isavar{P}\ {\isacharequal}{\kern0pt}\ \isaconst{kS{\isachardot}{\kern0pt}valid}\ \isavar{P}}%
}%
\SNIP{Hybrids-Paper-Statements:thm:sri-entailsU-iff-0}{%
\isakeywordONE{thm}\isamarkupfalse%
\ sri{\isacharunderscore}{\kern0pt}entailsU{\isacharunderscore}{\kern0pt}iff%
\isanewline%
}%
\SNIP{Hybrids-Paper-Statements:thm:sri-entailsU-iff-1}{%
\isa{\isaconst{prf{\isacharunderscore}{\kern0pt}derives{\isachardot}{\kern0pt}entails}\ \isaconst{sri{\isacharunderscore}{\kern0pt}derivesU}\ \isavar{{\isasymGamma}}\ \isavar{c}\ {\isacharequal}{\kern0pt}\ {\isacharparenleft}{\kern0pt}\isavar{{\isasymGamma}}\ {\isasymturnstile}\ \isavar{c}{\isacharparenright}{\kern0pt}}%
}%
\SNIP{Hybrids-Paper-Statements:thm:sri-provesU-iff-0}{%
\isakeywordONE{thm}\isamarkupfalse%
\ sri{\isacharunderscore}{\kern0pt}provesU{\isacharunderscore}{\kern0pt}iff%
\isanewline%
}%
\SNIP{Hybrids-Paper-Statements:thm:sri-provesU-iff-1}{%
\isa{\isaconst{prf{\isacharunderscore}{\kern0pt}derives{\isachardot}{\kern0pt}proves}\ \isaconst{sri{\isacharunderscore}{\kern0pt}derivesU}\ \isavar{P}\ \isavar{{\isasymGamma}}\ \isavar{c}\ {\isacharequal}{\kern0pt}\ {\isacharparenleft}{\kern0pt}\isavar{P}\ {\isasymP}{\isasymlbrakk}\isavar{{\isasymGamma}}\ {\isasymturnstile}\ \isavar{c}{\isasymrbrakk}{\isacharparenright}{\kern0pt}}%
}%
\SNIP{Hybrids-Paper-Statements:context:sri-tab-rev+4-0}{%
\isakeywordONE{context}\isamarkupfalse%
\ sri{\isacharunderscore}{\kern0pt}tab{\isacharunderscore}{\kern0pt}rev%
}%
\SNIP{Hybrids-Paper-Statements:thm:rkr-ouniv-sound-0}{%
\isakeywordONE{thm}\isamarkupfalse%
\ rkr{\isacharunderscore}{\kern0pt}ouniv{\isacharunderscore}{\kern0pt}sound%
\isanewline%
}%
\SNIP{Hybrids-Paper-Statements:thm:rkr-ouniv-sound-1}{%
\isa{\isaconst{rkr{\isacharunderscore}{\kern0pt}ent}\ {\isasymemptyset}\ {\isacharparenleft}{\kern0pt}\isaconst{ouniv}\ \isavar{x}{\isacharparenright}{\kern0pt}\ {\isasymLongrightarrow}\ \isavar{x}\ {\isasymin}\ {\isacharminus}{\kern0pt}\ \isaconst{diagK}}%
}%
\SNIP{Hybrids-Paper-Statements:thm:rkr-sound-0}{%
\isakeywordONE{thm}\isamarkupfalse%
\ rkr{\isacharunderscore}{\kern0pt}sound%
\isanewline%
}%
\SNIP{Hybrids-Paper-Statements:thm:rkr-sound-1}{%
\isa{\isaconst{sri{\isacharunderscore}{\kern0pt}sound}\ \isafree{slt}\ \isafree{sR}\ \isafree{E}\ \isafree{ar}\ \isafree{lv}\ \isafree{ante}\ \isaconst{sri{\isacharunderscore}{\kern0pt}noX}}%
}%
\SNIP{Hybrids-Paper-Statements:thm:sgm-gfix-pg-0}{%
\isakeywordONE{thm}\isamarkupfalse%
\ sgm{\isacharunderscore}{\kern0pt}gfix{\isacharunderscore}{\kern0pt}pg%
\isanewline%
}%
\SNIP{Hybrids-Paper-Statements:thm:sgm-gfix-pg-1}{%
\isa{\isaconst{sgm{\isacharunderscore}{\kern0pt}pg}\ \isafree{slt}\ \isafree{sR}\ \isafree{E}\ \isafree{ar}\ \isafree{lv}\ \isafree{ante}\ \isaconst{sgf{\isacharunderscore}{\kern0pt}gfix}}%
}%
\SNIP{Hybrids-Paper-Statements:context:sri-hostv0-0}{%
\isakeywordONE{context}\isamarkupfalse%
\ sri{\isacharunderscore}{\kern0pt}hostv{\isadigit{0}}%
}%
\SNIP{Hybrids-Paper-Statements:thm:sri-E-sound-0}{%
\isakeywordONE{thm}\isamarkupfalse%
\ sri{\isacharunderscore}{\kern0pt}E{\isacharunderscore}{\kern0pt}sound%
\isanewline%
}%
\SNIP{Hybrids-Paper-Statements:thm:sri-E-sound-1}{%
\isa{{\isasymlbrakk}\isavar{k}\ {\isasymin}\ \isafree{E}{\isacharsemicolon}{\kern0pt}\ \isaconst{length}\ \isavar{ts}\ {\isacharequal}{\kern0pt}\ \isafree{ar}\ \isavar{k}{\isacharsemicolon}{\kern0pt}\ \isavar{{\isasymGamma}}\ {\isasymturnstile}\ \isaconst{sri{\isacharunderscore}{\kern0pt}F}\ \isavar{k}\ \isavar{ts}\ \isavar{b}{\isacharsemicolon}{\kern0pt}\ \isaconst{sri{\isacharunderscore}{\kern0pt}owsjt}\ \isavar{{\isasymGamma}}\ {\isacharparenleft}{\kern0pt}\isaconst{sri{\isacharunderscore}{\kern0pt}F}\ \isavar{k}\ \isavar{ts}\ \isavar{b}{\isacharparenright}{\kern0pt}{\isacharsemicolon}{\kern0pt}\ \isaconst{sri{\isacharunderscore}{\kern0pt}owsjt}\ \isavar{{\isasymGamma}}\ {\isacharparenleft}{\kern0pt}\isafree{ante}\ \isavar{k}\ \isavar{ts}{\isacharparenright}{\kern0pt}{\isasymrbrakk}\ {\isasymLongrightarrow}\ \isaconst{sri{\isacharunderscore}{\kern0pt}owsjt}\ \isavar{{\isasymGamma}}\ \isavar{b}}%
}%
\SNIP{Hybrids-Paper-Statements:thm:sri-E-step-0}{%
\isakeywordONE{thm}\isamarkupfalse%
\ sri{\isacharunderscore}{\kern0pt}E{\isacharunderscore}{\kern0pt}step%
\isanewline%
}%
\SNIP{Hybrids-Paper-Statements:thm:sri-E-step-1}{%
\isa{{\isasymlbrakk}\isaconst{kS{\isachardot}{\kern0pt}valid}\ \isavar{P{\isacharprime}{\kern0pt}}{\isacharsemicolon}{\kern0pt}\ \isaconst{sri{\isacharunderscore}{\kern0pt}E}\ \isavar{P{\isacharprime}{\kern0pt}}\ \isavar{H}\ \isavar{c}{\isacharsemicolon}{\kern0pt}\ {\isasymAnd}\isabound{H}\ \isabound{c}{\isachardot}{\kern0pt}\ {\isasymlbrakk}\isavar{P{\isacharprime}{\kern0pt}}\ {\isasymC}{\isasymlbrakk}\isabound{H}\ {\isasymturnstile}\ \isabound{c}{\isasymrbrakk}{\isacharsemicolon}{\kern0pt}\ \isaconst{wfcW}\ {\isacharparenleft}{\kern0pt}\isaconst{wftx}\ \isafree{E}{\isacharparenright}{\kern0pt}\ \isabound{H}{\isasymrbrakk}\ {\isasymLongrightarrow}\ \isaconst{sri{\isacharunderscore}{\kern0pt}owsjt}\ \isabound{H}\ \isabound{c}{\isacharsemicolon}{\kern0pt}\ \isaconst{wfcW}\ {\isacharparenleft}{\kern0pt}\isaconst{wftx}\ \isafree{E}{\isacharparenright}{\kern0pt}\ \isavar{H}{\isasymrbrakk}\ {\isasymLongrightarrow}\ \isaconst{sri{\isacharunderscore}{\kern0pt}owsjt}\ \isavar{H}\ \isavar{c}}%
}%
\SNIP{Hybrids-Paper-Statements:thm:sri-sound-iff-truths-0}{%
\isakeywordONE{thm}\isamarkupfalse%
\ sri{\isacharunderscore}{\kern0pt}sound{\isacharunderscore}{\kern0pt}iff{\isacharunderscore}{\kern0pt}truths%
\isanewline%
}%
\SNIP{Hybrids-Paper-Statements:thm:sri-sound-iff-truths-1}{%
\isa{\isaconst{sri{\isacharunderscore}{\kern0pt}sound}\ \isafree{slt}\ \isafree{sR}\ \isafree{E}\ \isafree{ar}\ \isafree{lv}\ \isafree{ante}\ \isafree{X}\ {\isacharequal}{\kern0pt}\ {\isacharparenleft}{\kern0pt}{\isasymforall}\isabound{c}{\isachardot}{\kern0pt}\ \isaconst{wftx}\ \isafree{E}\ \isabound{c}\ {\isasymlongrightarrow}\ {\isacharparenleft}{\kern0pt}{\isasymemptyset}\ {\isasymturnstile}\ \isabound{c}{\isacharparenright}{\kern0pt}\ {\isacharequal}{\kern0pt}\ {\isacharparenleft}{\kern0pt}{\isasymexists}\isabound{s}{\isachardot}{\kern0pt}\ \isaconst{rkT}\ \isabound{s}\ \isabound{c}\ {\isasymlbrace}\isaconst{True}{\isasymrbrace}{\isacharparenright}{\kern0pt}{\isacharparenright}{\kern0pt}}%
}%
\SNIP{Hybrids-Paper-Statements:context:sri-ordv-0}{%
\isakeywordONE{context}\isamarkupfalse%
\ sri{\isacharunderscore}{\kern0pt}ordv%
}%
\SNIP{Hybrids-Paper-Statements:thm:sri-R-val-0}{%
\isakeywordONE{thm}\isamarkupfalse%
\ sri{\isacharunderscore}{\kern0pt}R{\isacharunderscore}{\kern0pt}val%
\isanewline%
}%
\SNIP{Hybrids-Paper-Statements:thm:sri-R-val-1}{%
\isa{{\isasymexists}\isabound{s}{\isachardot}{\kern0pt}\ \isaconst{wosr}\ \isabound{s}\ {\isacharparenleft}{\kern0pt}\isafree{sR}\ \isavar{r}\ \isactrlbold {\isasymcdot}\ {\isacharparenleft}{\kern0pt}\isactrlbold n\isavar{a}{\isacharparenright}{\kern0pt}\ \isactrlbold {\isasymcdot}\ {\isacharparenleft}{\kern0pt}\isactrlbold n\isavar{b}{\isacharparenright}{\kern0pt}{\isacharparenright}{\kern0pt}\ {\isasymlbrace}\isafree{slt}\ \isavar{r}\ \isavar{a}\ \isavar{b}{\isasymrbrace}}%
}%
\SNIP{Hybrids-Paper-Statements:thm:sri-accs-zero-0}{%
\isakeywordONE{thm}\isamarkupfalse%
\ sri{\isacharunderscore}{\kern0pt}accs{\isacharunderscore}{\kern0pt}zero%
\isanewline%
}%
\SNIP{Hybrids-Paper-Statements:thm:sri-accs-zero-1}{%
\isa{{\isadigit{0}}\ {\isasymin}\ \isaconst{sri{\isacharunderscore}{\kern0pt}accs}\ \isavar{r}}%
}%
\SNIP{Hybrids-Paper-Statements:thm:sri-lex-trans-0}{%
\isakeywordONE{thm}\isamarkupfalse%
\ sri{\isacharunderscore}{\kern0pt}lex{\isacharunderscore}{\kern0pt}trans%
\isanewline%
}%
\SNIP{Hybrids-Paper-Statements:thm:sri-lex-trans-1}{%
\isa{\isaconst{trans}\ \isaconst{sri{\isacharunderscore}{\kern0pt}lex}}%
}%
\SNIP{Hybrids-Paper-Statements:thm:sri-lt-irrefl-0}{%
\isakeywordONE{thm}\isamarkupfalse%
\ sri{\isacharunderscore}{\kern0pt}lt{\isacharunderscore}{\kern0pt}irrefl%
\isanewline%
}%
\SNIP{Hybrids-Paper-Statements:thm:sri-lt-irrefl-1}{%
\isa{{\isasymnot}\ \isafree{slt}\ \isavar{r}\ \isavar{x}\ \isavar{x}}%
}%
\SNIP{Hybrids-Paper-Statements:thm:sri-lt-ntrans-0}{%
\isakeywordONE{thm}\isamarkupfalse%
\ sri{\isacharunderscore}{\kern0pt}lt{\isacharunderscore}{\kern0pt}ntrans%
\isanewline%
}%
\SNIP{Hybrids-Paper-Statements:thm:sri-lt-ntrans-1}{%
\isa{{\isasymlbrakk}{\isasymnot}\ \isafree{slt}\ \isavar{r}\ \isavar{x}\ \isavar{y}{\isacharsemicolon}{\kern0pt}\ {\isasymnot}\ \isafree{slt}\ \isavar{r}\ \isavar{y}\ \isavar{z}{\isasymrbrakk}\ {\isasymLongrightarrow}\ {\isasymnot}\ \isafree{slt}\ \isavar{r}\ \isavar{x}\ \isavar{z}}%
}%
\SNIP{Hybrids-Paper-Statements:thm:sri-lt-trans-0}{%
\isakeywordONE{thm}\isamarkupfalse%
\ sri{\isacharunderscore}{\kern0pt}lt{\isacharunderscore}{\kern0pt}trans%
\isanewline%
}%
\SNIP{Hybrids-Paper-Statements:thm:sri-lt-trans-1}{%
\isa{{\isasymlbrakk}\isafree{slt}\ \isavar{r}\ \isavar{x}\ \isavar{y}{\isacharsemicolon}{\kern0pt}\ \isafree{slt}\ \isavar{r}\ \isavar{y}\ \isavar{z}{\isasymrbrakk}\ {\isasymLongrightarrow}\ \isafree{slt}\ \isavar{r}\ \isavar{x}\ \isavar{z}}%
}%
\SNIP{Hybrids-Paper-Statements:thm:sri-lt-zero-0}{%
\isakeywordONE{thm}\isamarkupfalse%
\ sri{\isacharunderscore}{\kern0pt}lt{\isacharunderscore}{\kern0pt}zero%
\isanewline%
}%
\SNIP{Hybrids-Paper-Statements:thm:sri-lt-zero-1}{%
\isa{{\isasymnot}\ \isafree{slt}\ \isavar{r}\ \isavar{x}\ {\isadigit{0}}}%
}%
\SNIP{Hybrids-Paper-Statements:context:sri-hostv+2-0}{%
\isakeywordONE{context}\isamarkupfalse%
\ sri{\isacharunderscore}{\kern0pt}hostv%
}%
\SNIP{Hybrids-Paper-Statements:thm:sri-gd-down-0}{%
\isakeywordONE{thm}\isamarkupfalse%
\ sri{\isacharunderscore}{\kern0pt}gd{\isacharunderscore}{\kern0pt}down%
\isanewline%
}%
\SNIP{Hybrids-Paper-Statements:thm:sri-gd-down-1}{%
\isa{{\isasymlbrakk}{\isasymAnd}\isabound{j}{\isachardot}{\kern0pt}\ \isafree{lv}\ \isabound{j}\ {\isasymle}\ \isavar{rz}\ {\isasymLongrightarrow}\ \isavar{Kp}\ \isabound{j}{\isacharsemicolon}{\kern0pt}\ {\isasymAnd}\isabound{k}\ \isabound{ns}{\isachardot}{\kern0pt}\ {\isasymlbrakk}\isabound{k}\ {\isasymin}\ \isafree{E}{\isacharsemicolon}{\kern0pt}\ \isaconst{length}\ \isabound{ns}\ {\isacharequal}{\kern0pt}\ \isafree{ar}\ \isabound{k}{\isacharsemicolon}{\kern0pt}\ \isaconst{sri{\isacharunderscore}{\kern0pt}lowN}\ \isavar{rz}\ \isavar{{\isasymbeta}}\ \isabound{k}\ \isabound{ns}{\isacharsemicolon}{\kern0pt}\ \isavar{Llow}\ {\isacharparenleft}{\kern0pt}\isafree{lv}\ \isabound{k}{\isacharparenright}{\kern0pt}\ {\isacharparenleft}{\kern0pt}\isafree{ante}\ \isabound{k}\ {\isacharparenleft}{\kern0pt}\isaconst{map}\ \isaconst{trm{\isacharunderscore}{\kern0pt}num}\ \isabound{ns}{\isacharparenright}{\kern0pt}{\isacharparenright}{\kern0pt}{\isasymrbrakk}\ {\isasymLongrightarrow}\ \isavar{Ltop}\ {\isacharparenleft}{\kern0pt}\isafree{lv}\ \isabound{k}{\isacharparenright}{\kern0pt}\ {\isacharparenleft}{\kern0pt}\isafree{ante}\ \isabound{k}\ {\isacharparenleft}{\kern0pt}\isaconst{map}\ \isaconst{trm{\isacharunderscore}{\kern0pt}num}\ \isabound{ns}{\isacharparenright}{\kern0pt}{\isacharparenright}{\kern0pt}{\isacharsemicolon}{\kern0pt}\ \isaconst{rkh}\ \isavar{Ltop}\ {\isacharparenleft}{\kern0pt}{\isasymlambda}{\isacharunderscore}{\kern0pt}{\isachardot}{\kern0pt}\ \isaconst{True}{\isacharparenright}{\kern0pt}\ \isavar{s}\ \isavar{t}\ \isavar{w}{\isasymrbrakk}\ {\isasymLongrightarrow}\ \isaconst{sri{\isacharunderscore}{\kern0pt}gd}\ \isafree{slt}\ \isafree{sR}\ \isafree{E}\ \isafree{lv}\ \isafree{ar}\ \isavar{rz}\ \isavar{{\isasymbeta}}\ {\isacharbraceleft}{\kern0pt}{\isacharbraceright}{\kern0pt}\ {\isacharbraceleft}{\kern0pt}{\isacharbraceright}{\kern0pt}\ \isavar{t}\ {\isasymlongrightarrow}\ {\isacharparenleft}{\kern0pt}{\isasymexists}\isabound{s{\isacharprime}{\kern0pt}}{\isachardot}{\kern0pt}\ \isaconst{rkh}\ \isavar{Llow}\ \isavar{Kp}\ \isabound{s{\isacharprime}{\kern0pt}}\ \isavar{t}\ \isavar{w}{\isacharparenright}{\kern0pt}\ {\isasymand}\ \isaconst{sri{\isacharunderscore}{\kern0pt}gdh}\ \isavar{rz}\ \isavar{{\isasymbeta}}\ \isavar{w}\isasep\isanewline%
}%
\SNIP{Hybrids-Paper-Statements:thm:sri-gd-down-2}{%
{\isasymlbrakk}{\isasymAnd}\isabound{j}{\isachardot}{\kern0pt}\ \isafree{lv}\ \isabound{j}\ {\isasymle}\ \isavar{rz}\ {\isasymLongrightarrow}\ \isavar{Kp}\ \isabound{j}{\isacharsemicolon}{\kern0pt}\ {\isasymAnd}\isabound{k}\ \isabound{ns}{\isachardot}{\kern0pt}\ {\isasymlbrakk}\isabound{k}\ {\isasymin}\ \isafree{E}{\isacharsemicolon}{\kern0pt}\ \isaconst{length}\ \isabound{ns}\ {\isacharequal}{\kern0pt}\ \isafree{ar}\ \isabound{k}{\isacharsemicolon}{\kern0pt}\ \isaconst{sri{\isacharunderscore}{\kern0pt}lowN}\ \isavar{rz}\ \isavar{{\isasymbeta}}\ \isabound{k}\ \isabound{ns}{\isacharsemicolon}{\kern0pt}\ \isavar{Llow}\ {\isacharparenleft}{\kern0pt}\isafree{lv}\ \isabound{k}{\isacharparenright}{\kern0pt}\ {\isacharparenleft}{\kern0pt}\isafree{ante}\ \isabound{k}\ {\isacharparenleft}{\kern0pt}\isaconst{map}\ \isaconst{trm{\isacharunderscore}{\kern0pt}num}\ \isabound{ns}{\isacharparenright}{\kern0pt}{\isacharparenright}{\kern0pt}{\isasymrbrakk}\ {\isasymLongrightarrow}\ \isavar{Ltop}\ {\isacharparenleft}{\kern0pt}\isafree{lv}\ \isabound{k}{\isacharparenright}{\kern0pt}\ {\isacharparenleft}{\kern0pt}\isafree{ante}\ \isabound{k}\ {\isacharparenleft}{\kern0pt}\isaconst{map}\ \isaconst{trm{\isacharunderscore}{\kern0pt}num}\ \isabound{ns}{\isacharparenright}{\kern0pt}{\isacharparenright}{\kern0pt}{\isacharsemicolon}{\kern0pt}\ \isaconst{rko}\ \isavar{Ltop}\ {\isacharparenleft}{\kern0pt}{\isasymlambda}{\isacharunderscore}{\kern0pt}{\isachardot}{\kern0pt}\ \isaconst{True}{\isacharparenright}{\kern0pt}\ \isavar{s}\ \isavar{t}\ \isavar{r}{\isasymrbrakk}\ {\isasymLongrightarrow}\ \isaconst{sri{\isacharunderscore}{\kern0pt}gd}\ \isafree{slt}\ \isafree{sR}\ \isafree{E}\ \isafree{lv}\ \isafree{ar}\ \isavar{rz}\ \isavar{{\isasymbeta}}\ {\isacharbraceleft}{\kern0pt}{\isacharbraceright}{\kern0pt}\ {\isacharbraceleft}{\kern0pt}{\isacharbraceright}{\kern0pt}\ \isavar{t}\ {\isasymlongrightarrow}\ {\isacharparenleft}{\kern0pt}{\isasymexists}\isabound{s{\isacharprime}{\kern0pt}}{\isachardot}{\kern0pt}\ \isaconst{rko}\ \isavar{Llow}\ \isavar{Kp}\ \isabound{s{\isacharprime}{\kern0pt}}\ \isavar{t}\ \isavar{r}{\isacharparenright}{\kern0pt}}%
}%
\SNIP{Hybrids-Paper-Statements:thm:sri-level-down-0}{%
\isakeywordONE{thm}\isamarkupfalse%
\ sri{\isacharunderscore}{\kern0pt}level{\isacharunderscore}{\kern0pt}down%
\isanewline%
}%
\SNIP{Hybrids-Paper-Statements:thm:sri-level-down-1}{%
\isa{{\isasymlbrakk}\isaconst{sri{\isacharunderscore}{\kern0pt}okE}\ {\isacharparenleft}{\kern0pt}{\isasymlambda}\isabound{j}{\isachardot}{\kern0pt}\ \isafree{lv}\ \isabound{j}\ {\isacharless}{\kern0pt}\ \isavar{l}{\isacharparenright}{\kern0pt}\ \isavar{{\isasymphi}}{\isacharsemicolon}{\kern0pt}\ \isaconst{rkT}\ \isavar{s}\ \isavar{{\isasymphi}}\ {\isasymlbrace}\isaconst{True}{\isasymrbrace}{\isasymrbrakk}\ {\isasymLongrightarrow}\ \isaconst{sri{\isacharunderscore}{\kern0pt}L}\ \isavar{l}\ \isavar{{\isasymphi}}}%
}%
\SNIP{Hybrids-Paper-Statements:thm:sri-level-mono-0}{%
\isakeywordONE{thm}\isamarkupfalse%
\ sri{\isacharunderscore}{\kern0pt}level{\isacharunderscore}{\kern0pt}mono%
\isanewline%
}%
\SNIP{Hybrids-Paper-Statements:thm:sri-level-mono-1}{%
\isa{{\isasymlbrakk}{\isacharparenleft}{\kern0pt}\isavar{lam{\isadigit{1}}{\isachardot}{\kern0pt}{\isadigit{0}}}{\isacharcomma}{\kern0pt}\ \isavar{lam{\isadigit{2}}{\isachardot}{\kern0pt}{\isadigit{0}}}{\isacharparenright}{\kern0pt}\ {\isasymin}\ \isaconst{sri{\isacharunderscore}{\kern0pt}lex}\ {\isasymor}\ \isavar{lam{\isadigit{1}}{\isachardot}{\kern0pt}{\isadigit{0}}}\ {\isacharequal}{\kern0pt}\ \isavar{lam{\isadigit{2}}{\isachardot}{\kern0pt}{\isadigit{0}}}{\isacharsemicolon}{\kern0pt}\ \isaconst{sri{\isacharunderscore}{\kern0pt}T}\ \isavar{lam{\isadigit{1}}{\isachardot}{\kern0pt}{\isadigit{0}}}\ \isavar{{\isasympsi}}{\isasymrbrakk}\ {\isasymLongrightarrow}\ \isaconst{sri{\isacharunderscore}{\kern0pt}T}\ \isavar{lam{\isadigit{2}}{\isachardot}{\kern0pt}{\isadigit{0}}}\ \isavar{{\isasympsi}}}%
}%
\SNIP{Hybrids-Paper-Statements:thm:sri-lt-false-val-0}{%
\isakeywordONE{thm}\isamarkupfalse%
\ sri{\isacharunderscore}{\kern0pt}lt{\isacharunderscore}{\kern0pt}false{\isacharunderscore}{\kern0pt}val%
\isanewline%
}%
\SNIP{Hybrids-Paper-Statements:thm:sri-lt-false-val-1}{%
\isa{{\isasymnot}\ \isafree{slt}\ \isavar{r}\ \isavar{k}\ \isavar{{\isasymbeta}}\ {\isasymLongrightarrow}\ {\isasymexists}\isabound{s}{\isachardot}{\kern0pt}\ \isaconst{rko}\ \isavar{L}\ \isavar{Kp}\ \isabound{s}\ {\isacharparenleft}{\kern0pt}\isactrlbold {\isasymnot}\isafree{sR}\ \isavar{r}\ \isactrlbold {\isasymcdot}\ {\isacharparenleft}{\kern0pt}\isactrlbold n\isavar{k}{\isacharparenright}{\kern0pt}\ \isactrlbold {\isasymcdot}\ {\isacharparenleft}{\kern0pt}\isactrlbold n\isavar{{\isasymbeta}}{\isacharparenright}{\kern0pt}{\isacharparenright}{\kern0pt}\ {\isasymlbrace}\isaconst{True}{\isasymrbrace}}%
}%
\SNIP{Hybrids-Paper-Statements:thm:sri-lt-not-false-0}{%
\isakeywordONE{thm}\isamarkupfalse%
\ sri{\isacharunderscore}{\kern0pt}lt{\isacharunderscore}{\kern0pt}not{\isacharunderscore}{\kern0pt}false%
\isanewline%
}%
\SNIP{Hybrids-Paper-Statements:thm:sri-lt-not-false-1}{%
\isa{{\isasymnot}\ \isafree{slt}\ \isavar{r}\ \isavar{k}\ \isavar{{\isasymbeta}}\ {\isasymLongrightarrow}\ {\isasymnot}\ \isaconst{rko}\ \isavar{L}\ \isavar{Kp}\ \isavar{s}\ {\isacharparenleft}{\kern0pt}\isactrlbold {\isasymnot}\isafree{sR}\ \isavar{r}\ \isactrlbold {\isasymcdot}\ {\isacharparenleft}{\kern0pt}\isactrlbold n\isavar{k}{\isacharparenright}{\kern0pt}\ \isactrlbold {\isasymcdot}\ {\isacharparenleft}{\kern0pt}\isactrlbold n\isavar{{\isasymbeta}}{\isacharparenright}{\kern0pt}{\isacharparenright}{\kern0pt}\ {\isasymlbrace}\isaconst{False}{\isasymrbrace}}%
}%
\SNIP{Hybrids-Paper-Statements:context:sri-host-lv+2-0}{%
\isakeywordONE{context}\isamarkupfalse%
\ sri{\isacharunderscore}{\kern0pt}host{\isacharunderscore}{\kern0pt}lv%
}%
\SNIP{Hybrids-Paper-Statements:thm:sri-lvl-downO-0}{%
\isakeywordONE{thm}\isamarkupfalse%
\ sri{\isacharunderscore}{\kern0pt}lvl{\isacharunderscore}{\kern0pt}downO%
\isanewline%
}%
\SNIP{Hybrids-Paper-Statements:thm:sri-lvl-downO-1}{%
\isa{{\isasymlbrakk}\isavar{k}\ {\isasymin}\ \isafree{E}{\isacharsemicolon}{\kern0pt}\ \isaconst{length}\ \isavar{ns}\ {\isacharequal}{\kern0pt}\ \isafree{ar}\ \isavar{k}{\isacharsemicolon}{\kern0pt}\ \isaconst{rkTO}\ \isavar{s}\ {\isacharparenleft}{\kern0pt}\isafree{ante}\ \isavar{k}\ {\isacharparenleft}{\kern0pt}\isaconst{map}\ \isaconst{trm{\isacharunderscore}{\kern0pt}num}\ \isavar{ns}{\isacharparenright}{\kern0pt}{\isacharparenright}{\kern0pt}\ {\isasymlbrace}\isaconst{True}{\isasymrbrace}{\isasymrbrakk}\ {\isasymLongrightarrow}\ \isaconst{sri{\isacharunderscore}{\kern0pt}LO}\ {\isacharparenleft}{\kern0pt}\isafree{lv}\ \isavar{k}{\isacharparenright}{\kern0pt}\ {\isacharparenleft}{\kern0pt}\isafree{ante}\ \isavar{k}\ {\isacharparenleft}{\kern0pt}\isaconst{map}\ \isaconst{trm{\isacharunderscore}{\kern0pt}num}\ \isavar{ns}{\isacharparenright}{\kern0pt}{\isacharparenright}{\kern0pt}}%
}%
\SNIP{Hybrids-Paper-Statements:context:rim-host-top-0}{%
\isakeywordONE{context}\isamarkupfalse%
\ rim{\isacharunderscore}{\kern0pt}host{\isacharunderscore}{\kern0pt}top%
}%
\SNIP{Hybrids-Paper-Statements:thm:top-E-0}{%
\isakeywordONE{thm}\isamarkupfalse%
\ top{\isacharunderscore}{\kern0pt}E%
\isanewline%
}%
\SNIP{Hybrids-Paper-Statements:thm:top-E-1}{%
\isa{{\isasymlbrakk}\isavar{{\isasymGamma}}\ {\isasymturnstile}\ \isafree{imp}\ \isavar{D}\ \isavar{x}\ \isavar{x{\isacharprime}{\kern0pt}}\ \isavar{w}\ \isavar{es}\ \isavar{b}{\isacharsemicolon}{\kern0pt}\ \isavar{{\isasymGamma}}\ {\isasymturnstile}\ \isaconst{rim{\isacharunderscore}{\kern0pt}hyp}\ \isafree{imp}\ \isavar{D}\ \isaconst{gmsV}\ \isavar{es}\ \isavar{x}\ \isavar{x{\isacharprime}{\kern0pt}}\ \isavar{w}{\isacharsemicolon}{\kern0pt}\ \isafree{W}\ \isavar{b}{\isasymrbrakk}\ {\isasymLongrightarrow}\ \isavar{{\isasymGamma}}\ {\isasymturnstile}\ \isavar{b}}%
}%
\SNIP{Hybrids-Paper-Statements:thm:top-I-0}{%
\isakeywordONE{thm}\isamarkupfalse%
\ top{\isacharunderscore}{\kern0pt}I%
\isanewline%
}%
\SNIP{Hybrids-Paper-Statements:thm:top-I-1}{%
\isa{{\isasymlbrakk}\isavar{{\isasymGamma}}\ {\isasymturnstile}\ \isavar{x}\ \isactrlbold N{\isacharsemicolon}{\kern0pt}\ \isavar{{\isasymGamma}}\ {\isasymturnstile}\ \isavar{x{\isacharprime}{\kern0pt}}\ \isactrlbold N{\isacharsemicolon}{\kern0pt}\ \isavar{{\isasymGamma}}\ {\isasymturnstile}\ \isavar{w}\ \isactrlbold N{\isacharsemicolon}{\kern0pt}\ {\isasymforall}\isabound{e}{\isasymin}\isaconst{set}\ \isavar{es}{\isachardot}{\kern0pt}\ \isavar{{\isasymGamma}}\ {\isasymturnstile}\ \isabound{e}\ \isactrlbold N{\isacharsemicolon}{\kern0pt}\ \isaconst{rim{\isacharunderscore}{\kern0pt}hyp}\ \isafree{imp}\ \isavar{D}\ \isaconst{gmsV}\ \isavar{es}\ \isavar{x}\ \isavar{x{\isacharprime}{\kern0pt}}\ \isavar{w}\ {\isasymtriangleright}\ \isavar{{\isasymGamma}}\ {\isasymturnstile}\ \isavar{b}{\isasymrbrakk}\ {\isasymLongrightarrow}\ \isavar{{\isasymGamma}}\ {\isasymturnstile}\ \isafree{imp}\ \isavar{D}\ \isavar{x}\ \isavar{x{\isacharprime}{\kern0pt}}\ \isavar{w}\ \isavar{es}\ \isavar{b}}%
}%
\SNIP{Hybrids-Paper-Statements:thm:top-S-0}{%
\isakeywordONE{thm}\isamarkupfalse%
\ top{\isacharunderscore}{\kern0pt}S%
\isanewline%
}%
\SNIP{Hybrids-Paper-Statements:thm:top-S-1}{%
\isa{\isaconst{rim{\isacharunderscore}{\kern0pt}impS}\ \isafree{imp}}%
}%
\SNIP{Hybrids-Paper-Statements:thm:top-WW-0}{%
\isakeywordONE{thm}\isamarkupfalse%
\ top{\isacharunderscore}{\kern0pt}WW%
\isanewline%
}%
\SNIP{Hybrids-Paper-Statements:thm:top-WW-1}{%
\isa{{\isasymlbrakk}\isafree{W}\ \isavar{x}{\isacharsemicolon}{\kern0pt}\ \isafree{W}\ \isavar{x{\isacharprime}{\kern0pt}}{\isacharsemicolon}{\kern0pt}\ \isafree{W}\ \isavar{w}{\isacharsemicolon}{\kern0pt}\ {\isasymforall}\isabound{e}{\isasymin}\isaconst{set}\ \isavar{es}{\isachardot}{\kern0pt}\ \isafree{W}\ \isabound{e}{\isacharsemicolon}{\kern0pt}\ \isafree{W}\ \isavar{b}{\isasymrbrakk}\ {\isasymLongrightarrow}\ \isafree{W}\ {\isacharparenleft}{\kern0pt}\isafree{imp}\ \isavar{D}\ \isavar{x}\ \isavar{x{\isacharprime}{\kern0pt}}\ \isavar{w}\ \isavar{es}\ \isavar{b}{\isacharparenright}{\kern0pt}}%
}%
\SNIP{Hybrids-Paper-Statements:context:sri-cod-0}{%
\isakeywordONE{context}\isamarkupfalse%
\ sri{\isacharunderscore}{\kern0pt}cod%
}%
\SNIP{Hybrids-Paper-Statements:thm:E-code+1-0}{%
\isakeywordONE{thm}\isamarkupfalse%
\ E{\isacharunderscore}{\kern0pt}code%
\isanewline%
}%
\SNIP{Hybrids-Paper-Statements:thm:E-code+1-1}{%
\isa{\isavar{k}\ {\isasymin}\ \isafree{E}\ {\isasymLongrightarrow}\ {\isadigit{1}}{\isadigit{0}}\ {\isasymle}\ \isavar{k}}%
}%
\SNIP{Hybrids-Paper-Statements:thm:sri-gd-app0+1-0}{%
\isakeywordONE{thm}\isamarkupfalse%
\ sri{\isacharunderscore}{\kern0pt}gd{\isacharunderscore}{\kern0pt}app{\isadigit{0}}%
\isanewline%
}%
\SNIP{Hybrids-Paper-Statements:thm:sri-gd-app0+1-1}{%
\isa{{\isasymlbrakk}\isaconst{sri{\isacharunderscore}{\kern0pt}gd}\ \isavar{slt}\ \isavar{sR}\ \isafree{E}\ \isavar{rk}\ \isavar{ar}\ \isavar{r{\isadigit{0}}{\isachardot}{\kern0pt}{\isadigit{0}}}\ \isavar{{\isasymbeta}}\ {\isacharbraceleft}{\kern0pt}{\isacharbraceright}{\kern0pt}\ {\isacharbraceleft}{\kern0pt}{\isacharbraceright}{\kern0pt}\ {\isacharparenleft}{\kern0pt}\isavar{t}\ \isactrlbold {\isasymcdot}\ \isavar{u}{\isacharparenright}{\kern0pt}{\isacharsemicolon}{\kern0pt}\ {\isasymlbrakk}\isaconst{sri{\isacharunderscore}{\kern0pt}gd}\ \isavar{slt}\ \isavar{sR}\ \isafree{E}\ \isavar{rk}\ \isavar{ar}\ \isavar{r{\isadigit{0}}{\isachardot}{\kern0pt}{\isadigit{0}}}\ \isavar{{\isasymbeta}}\ {\isacharbraceleft}{\kern0pt}{\isacharbraceright}{\kern0pt}\ {\isacharbraceleft}{\kern0pt}{\isacharbraceright}{\kern0pt}\ \isavar{t}{\isacharsemicolon}{\kern0pt}\ \isaconst{sri{\isacharunderscore}{\kern0pt}gd}\ \isavar{slt}\ \isavar{sR}\ \isafree{E}\ \isavar{rk}\ \isavar{ar}\ \isavar{r{\isadigit{0}}{\isachardot}{\kern0pt}{\isadigit{0}}}\ \isavar{{\isasymbeta}}\ {\isacharbraceleft}{\kern0pt}{\isacharbraceright}{\kern0pt}\ {\isacharbraceleft}{\kern0pt}{\isacharbraceright}{\kern0pt}\ \isavar{u}{\isasymrbrakk}\ {\isasymLongrightarrow}\ \isavar{thesis}{\isacharsemicolon}{\kern0pt}\ {\isasymAnd}\isabound{b}{\isachardot}{\kern0pt}\ {\isasymlbrakk}\isavar{t}\ {\isacharequal}{\kern0pt}\ \isactrlbold A{\isacharsemicolon}{\kern0pt}\ \isavar{u}\ {\isacharequal}{\kern0pt}\ \isactrlbold {\isasymlambda}\isabound{b}{\isacharsemicolon}{\kern0pt}\ \isaconst{sri{\isacharunderscore}{\kern0pt}gd}\ \isavar{slt}\ \isavar{sR}\ \isafree{E}\ \isavar{rk}\ \isavar{ar}\ \isavar{r{\isadigit{0}}{\isachardot}{\kern0pt}{\isadigit{0}}}\ \isavar{{\isasymbeta}}\ {\isacharbraceleft}{\kern0pt}{\isadigit{0}}{\isacharbraceright}{\kern0pt}\ {\isacharbraceleft}{\kern0pt}{\isacharbraceright}{\kern0pt}\ \isabound{b}{\isasymrbrakk}\ {\isasymLongrightarrow}\ \isavar{thesis}{\isacharsemicolon}{\kern0pt}\ {\isasymAnd}\isabound{b}\ \isabound{k}{\isachardot}{\kern0pt}\ {\isasymlbrakk}\isavar{t}\ {\isacharequal}{\kern0pt}\ \isactrlbold {\isasymlambda}\isabound{b}{\isacharsemicolon}{\kern0pt}\ \isavar{u}\ {\isacharequal}{\kern0pt}\ \isactrlbold n\isabound{k}{\isacharsemicolon}{\kern0pt}\ \isaconst{sri{\isacharunderscore}{\kern0pt}gd}\ \isavar{slt}\ \isavar{sR}\ \isafree{E}\ \isavar{rk}\ \isavar{ar}\ \isavar{r{\isadigit{0}}{\isachardot}{\kern0pt}{\isadigit{0}}}\ \isavar{{\isasymbeta}}\ {\isacharbraceleft}{\kern0pt}{\isadigit{0}}{\isacharbraceright}{\kern0pt}\ {\isacharbraceleft}{\kern0pt}{\isacharbraceright}{\kern0pt}\ \isabound{b}{\isasymrbrakk}\ {\isasymLongrightarrow}\ \isavar{thesis}{\isacharsemicolon}{\kern0pt}\ {\isasymAnd}\isabound{j}\ \isabound{k}{\isachardot}{\kern0pt}\ {\isasymlbrakk}\isavar{t}\ {\isacharequal}{\kern0pt}\ \isaconst{trmOpr}\ \isabound{j}\ {\isadigit{0}}\ {\isacharbrackleft}{\kern0pt}{\isacharbrackright}{\kern0pt}{\isacharsemicolon}{\kern0pt}\ \isabound{j}\ {\isasymin}\ \isafree{E}{\isacharsemicolon}{\kern0pt}\ \isavar{rk}\ \isabound{j}\ {\isacharequal}{\kern0pt}\ \isavar{r{\isadigit{0}}{\isachardot}{\kern0pt}{\isadigit{0}}}{\isacharsemicolon}{\kern0pt}\ {\isadigit{0}}\ {\isacharless}{\kern0pt}\ \isavar{ar}\ \isabound{j}{\isacharsemicolon}{\kern0pt}\ \isavar{u}\ {\isacharequal}{\kern0pt}\ \isactrlbold n\isabound{k}{\isacharsemicolon}{\kern0pt}\ \isavar{slt}\ \isavar{r{\isadigit{0}}{\isachardot}{\kern0pt}{\isadigit{0}}}\ \isabound{k}\ \isavar{{\isasymbeta}}{\isasymrbrakk}\ {\isasymLongrightarrow}\ \isavar{thesis}{\isasymrbrakk}\ {\isasymLongrightarrow}\ \isavar{thesis}}%
}%
\SNIP{Hybrids-Paper-Statements:thm:sri-gd-bsub+1-0}{%
\isakeywordONE{thm}\isamarkupfalse%
\ sri{\isacharunderscore}{\kern0pt}gd{\isacharunderscore}{\kern0pt}bsub%
\isanewline%
}%
\SNIP{Hybrids-Paper-Statements:thm:sri-gd-bsub+1-1}{%
\isa{{\isasymlbrakk}\isaconst{sri{\isacharunderscore}{\kern0pt}gd}\ \isavar{slt}\ \isavar{sR}\ \isafree{E}\ \isavar{rk}\ \isavar{ar}\ \isavar{r{\isadigit{0}}{\isachardot}{\kern0pt}{\isadigit{0}}}\ \isavar{{\isasymbeta}}\ {\isacharbraceleft}{\kern0pt}{\isacharbraceright}{\kern0pt}\ {\isacharbraceleft}{\kern0pt}{\isacharbraceright}{\kern0pt}\ \isavar{b}{\isacharsemicolon}{\kern0pt}\ \isaconst{sri{\isacharunderscore}{\kern0pt}gd}\ \isavar{slt}\ \isavar{sR}\ \isafree{E}\ \isavar{rk}\ \isavar{ar}\ \isavar{r{\isadigit{0}}{\isachardot}{\kern0pt}{\isadigit{0}}}\ \isavar{{\isasymbeta}}\ {\isacharbraceleft}{\kern0pt}{\isacharbraceright}{\kern0pt}\ {\isacharbraceleft}{\kern0pt}{\isacharbraceright}{\kern0pt}\ \isavar{u}{\isacharsemicolon}{\kern0pt}\ \isaconst{Syntax{\isacharunderscore}{\kern0pt}Term{\isachardot}{\kern0pt}closed}\ {\isacharparenleft}{\kern0pt}\isavar{sR}\ \isavar{r{\isadigit{0}}{\isachardot}{\kern0pt}{\isadigit{0}}}{\isacharparenright}{\kern0pt}{\isasymrbrakk}\ {\isasymLongrightarrow}\ \isaconst{sri{\isacharunderscore}{\kern0pt}gd}\ \isavar{slt}\ \isavar{sR}\ \isafree{E}\ \isavar{rk}\ \isavar{ar}\ \isavar{r{\isadigit{0}}{\isachardot}{\kern0pt}{\isadigit{0}}}\ \isavar{{\isasymbeta}}\ {\isacharbraceleft}{\kern0pt}{\isacharbraceright}{\kern0pt}\ {\isacharbraceleft}{\kern0pt}{\isacharbraceright}{\kern0pt}\ {\isacharparenleft}{\kern0pt}\isaconst{bsub}\ \isavar{u}\ \isavar{b}{\isacharparenright}{\kern0pt}}%
}%
\SNIP{Hybrids-Paper-Statements:thm:sri-gd-c-inv+1-0}{%
\isakeywordONE{thm}\isamarkupfalse%
\ sri{\isacharunderscore}{\kern0pt}gd{\isacharunderscore}{\kern0pt}c{\isacharunderscore}{\kern0pt}inv%
\isanewline%
}%
\SNIP{Hybrids-Paper-Statements:thm:sri-gd-c-inv+1-1}{%
\isa{{\isasymlbrakk}\isaconst{sri{\isacharunderscore}{\kern0pt}gd}\ \isavar{slt}\ \isavar{sR}\ \isafree{E}\ \isavar{rk}\ \isavar{ar}\ \isavar{r{\isadigit{0}}{\isachardot}{\kern0pt}{\isadigit{0}}}\ \isavar{{\isasymbeta}}\ \isavar{N}\ \isavar{M}\ {\isacharparenleft}{\kern0pt}\isaconst{trmOpr}\ \isavar{k}\ {\isadigit{0}}\ {\isacharbrackleft}{\kern0pt}{\isacharbrackright}{\kern0pt}{\isacharparenright}{\kern0pt}{\isacharsemicolon}{\kern0pt}\ \isavar{k}\ {\isasymin}\ \isafree{E}{\isasymrbrakk}\ {\isasymLongrightarrow}\ \isavar{rk}\ \isavar{k}\ {\isacharless}{\kern0pt}\ \isavar{r{\isadigit{0}}{\isachardot}{\kern0pt}{\isadigit{0}}}}%
}%
\SNIP{Hybrids-Paper-Statements:thm:sri-gd-inst+1-0}{%
\isakeywordONE{thm}\isamarkupfalse%
\ sri{\isacharunderscore}{\kern0pt}gd{\isacharunderscore}{\kern0pt}inst%
\isanewline%
}%
\SNIP{Hybrids-Paper-Statements:thm:sri-gd-inst+1-1}{%
\isa{{\isasymlbrakk}\isaconst{sri{\isacharunderscore}{\kern0pt}gd}\ \isavar{slt}\ \isavar{sR}\ \isafree{E}\ \isavar{rk}\ \isavar{ar}\ \isavar{r{\isadigit{0}}{\isachardot}{\kern0pt}{\isadigit{0}}}\ \isavar{{\isasymbeta}}\ {\isacharbraceleft}{\kern0pt}{\isadigit{0}}{\isacharbraceright}{\kern0pt}\ {\isacharbraceleft}{\kern0pt}{\isacharbraceright}{\kern0pt}\ \isavar{b}{\isacharsemicolon}{\kern0pt}\ \isaconst{Syntax{\isacharunderscore}{\kern0pt}Term{\isachardot}{\kern0pt}closed}\ {\isacharparenleft}{\kern0pt}\isavar{sR}\ \isavar{r{\isadigit{0}}{\isachardot}{\kern0pt}{\isadigit{0}}}{\isacharparenright}{\kern0pt}{\isasymrbrakk}\ {\isasymLongrightarrow}\ \isaconst{sri{\isacharunderscore}{\kern0pt}gd}\ \isavar{slt}\ \isavar{sR}\ \isafree{E}\ \isavar{rk}\ \isavar{ar}\ \isavar{r{\isadigit{0}}{\isachardot}{\kern0pt}{\isadigit{0}}}\ \isavar{{\isasymbeta}}\ {\isacharbraceleft}{\kern0pt}{\isacharbraceright}{\kern0pt}\ {\isacharbraceleft}{\kern0pt}{\isacharbraceright}{\kern0pt}\ {\isacharparenleft}{\kern0pt}\isaconst{bsub}\ {\isacharparenleft}{\kern0pt}\isactrlbold n\isavar{k}{\isacharparenright}{\kern0pt}\ \isavar{b}{\isacharparenright}{\kern0pt}}%
}%
\SNIP{Hybrids-Paper-Statements:thm:sri-gd-num+1-0}{%
\isakeywordONE{thm}\isamarkupfalse%
\ sri{\isacharunderscore}{\kern0pt}gd{\isacharunderscore}{\kern0pt}num%
\isanewline%
}%
\SNIP{Hybrids-Paper-Statements:thm:sri-gd-num+1-1}{%
\isa{\isaconst{sri{\isacharunderscore}{\kern0pt}gd}\ \isavar{slt}\ \isavar{sR}\ \isafree{E}\ \isavar{rk}\ \isavar{ar}\ \isavar{r{\isadigit{0}}{\isachardot}{\kern0pt}{\isadigit{0}}}\ \isavar{{\isasymbeta}}\ \isavar{N}\ \isavar{M}\ {\isacharparenleft}{\kern0pt}\isactrlbold n\isavar{k}{\isacharparenright}{\kern0pt}}%
}%
\SNIP{Hybrids-Paper-Statements:thm:sri-gd-or0+1-0}{%
\isakeywordONE{thm}\isamarkupfalse%
\ sri{\isacharunderscore}{\kern0pt}gd{\isacharunderscore}{\kern0pt}or{\isadigit{0}}%
\isanewline%
}%
\SNIP{Hybrids-Paper-Statements:thm:sri-gd-or0+1-1}{%
\isa{{\isasymlbrakk}\isaconst{sri{\isacharunderscore}{\kern0pt}gd}\ \isavar{slt}\ \isavar{sR}\ \isafree{E}\ \isavar{rk}\ \isavar{ar}\ \isavar{r{\isadigit{0}}{\isachardot}{\kern0pt}{\isadigit{0}}}\ \isavar{{\isasymbeta}}\ {\isacharbraceleft}{\kern0pt}{\isacharbraceright}{\kern0pt}\ {\isacharbraceleft}{\kern0pt}{\isacharbraceright}{\kern0pt}\ {\isacharparenleft}{\kern0pt}\isavar{a}\ \isactrlbold {\isasymor}\ \isavar{b}{\isacharparenright}{\kern0pt}{\isacharsemicolon}{\kern0pt}\ \isaconst{wft}\ {\isacharparenleft}{\kern0pt}\isavar{sR}\ \isavar{r{\isadigit{0}}{\isachardot}{\kern0pt}{\isadigit{0}}}{\isacharparenright}{\kern0pt}{\isasymrbrakk}\ {\isasymLongrightarrow}\ \isaconst{sri{\isacharunderscore}{\kern0pt}gd}\ \isavar{slt}\ \isavar{sR}\ \isafree{E}\ \isavar{rk}\ \isavar{ar}\ \isavar{r{\isadigit{0}}{\isachardot}{\kern0pt}{\isadigit{0}}}\ \isavar{{\isasymbeta}}\ {\isacharbraceleft}{\kern0pt}{\isacharbraceright}{\kern0pt}\ {\isacharbraceleft}{\kern0pt}{\isacharbraceright}{\kern0pt}\ \isavar{a}\ {\isasymand}\ {\isacharparenleft}{\kern0pt}\isaconst{sri{\isacharunderscore}{\kern0pt}gd}\ \isavar{slt}\ \isavar{sR}\ \isafree{E}\ \isavar{rk}\ \isavar{ar}\ \isavar{r{\isadigit{0}}{\isachardot}{\kern0pt}{\isadigit{0}}}\ \isavar{{\isasymbeta}}\ {\isacharbraceleft}{\kern0pt}{\isacharbraceright}{\kern0pt}\ {\isacharbraceleft}{\kern0pt}{\isacharbraceright}{\kern0pt}\ \isavar{b}\ {\isasymor}\ {\isacharparenleft}{\kern0pt}{\isasymexists}\isabound{k}{\isachardot}{\kern0pt}\ \isavar{a}\ {\isacharequal}{\kern0pt}\ \isactrlbold {\isasymnot}\isavar{sR}\ \isavar{r{\isadigit{0}}{\isachardot}{\kern0pt}{\isadigit{0}}}\ \isactrlbold {\isasymcdot}\ {\isacharparenleft}{\kern0pt}\isactrlbold n\isabound{k}{\isacharparenright}{\kern0pt}\ \isactrlbold {\isasymcdot}\ {\isacharparenleft}{\kern0pt}\isactrlbold n\isavar{{\isasymbeta}}{\isacharparenright}{\kern0pt}\ {\isasymand}\ {\isasymnot}\ \isavar{slt}\ \isavar{r{\isadigit{0}}{\isachardot}{\kern0pt}{\isadigit{0}}}\ \isabound{k}\ \isavar{{\isasymbeta}}{\isacharparenright}{\kern0pt}\ {\isasymor}\ {\isacharparenleft}{\kern0pt}{\isasymexists}\isabound{m}\ \isabound{k}{\isachardot}{\kern0pt}\ \isavar{a}\ {\isacharequal}{\kern0pt}\ \isactrlbold {\isasymnot}\isactrlbold n\isabound{m}\ \isactrlbold {\isacharequal}{\kern0pt}\ \isactrlbold n\isabound{k}\ {\isasymand}\ \isabound{m}\ {\isasymnoteq}\ \isabound{k}{\isacharparenright}{\kern0pt}{\isacharparenright}{\kern0pt}}%
}%
\SNIP{Hybrids-Paper-Statements:thm:sri-gd-subst+1-0}{%
\isakeywordONE{thm}\isamarkupfalse%
\ sri{\isacharunderscore}{\kern0pt}gd{\isacharunderscore}{\kern0pt}subst%
\isanewline%
}%
\SNIP{Hybrids-Paper-Statements:thm:sri-gd-subst+1-1}{%
\isa{{\isasymlbrakk}\isaconst{sri{\isacharunderscore}{\kern0pt}gd}\ \isavar{slt}\ \isavar{sR}\ \isafree{E}\ \isavar{rk}\ \isavar{ar}\ \isavar{r{\isadigit{0}}{\isachardot}{\kern0pt}{\isadigit{0}}}\ \isavar{{\isasymbeta}}\ \isavar{N}\ \isavar{M}\ \isavar{t}{\isacharsemicolon}{\kern0pt}\ \isavar{M}\ {\isasymsubseteq}\ \isavar{N}{\isacharsemicolon}{\kern0pt}\ \isaconst{sri{\isacharunderscore}{\kern0pt}sc}\ \isavar{slt}\ \isavar{sR}\ \isafree{E}\ \isavar{rk}\ \isavar{ar}\ \isavar{r{\isadigit{0}}{\isachardot}{\kern0pt}{\isadigit{0}}}\ \isavar{{\isasymbeta}}\ \isavar{N}\ \isavar{M}\ \isavar{f}\ \isavar{N{\isacharprime}{\kern0pt}}\ \isavar{M{\isacharprime}{\kern0pt}}{\isacharsemicolon}{\kern0pt}\ \isaconst{Syntax{\isacharunderscore}{\kern0pt}Term{\isachardot}{\kern0pt}closed}\ {\isacharparenleft}{\kern0pt}\isavar{sR}\ \isavar{r{\isadigit{0}}{\isachardot}{\kern0pt}{\isadigit{0}}}{\isacharparenright}{\kern0pt}{\isasymrbrakk}\ {\isasymLongrightarrow}\ \isaconst{sri{\isacharunderscore}{\kern0pt}gd}\ \isavar{slt}\ \isavar{sR}\ \isafree{E}\ \isavar{rk}\ \isavar{ar}\ \isavar{r{\isadigit{0}}{\isachardot}{\kern0pt}{\isadigit{0}}}\ \isavar{{\isasymbeta}}\ \isavar{N{\isacharprime}{\kern0pt}}\ \isavar{M{\isacharprime}{\kern0pt}}\ {\isacharparenleft}{\kern0pt}\isavar{f}\ {\isasymdownharpoonleft}\ \isavar{t}{\isacharparenright}{\kern0pt}}%
}%
\SNIP{Hybrids-Paper-Statements:context:ga-false-eq-0}{%
\isakeywordONE{context}\isamarkupfalse%
\ ga{\isacharunderscore}{\kern0pt}false{\isacharunderscore}{\kern0pt}eq%
}%
\SNIP{Hybrids-Paper-Statements:thm:ir-false-eqE+2-0}{%
\isakeywordONE{thm}\isamarkupfalse%
\ ir{\isacharunderscore}{\kern0pt}false{\isacharunderscore}{\kern0pt}eqE%
\isanewline%
}%
\SNIP{Hybrids-Paper-Statements:thm:ir-false-eqE+2-1}{%
\isa{\isavar{{\isasymGamma}}\ {\isasymturnstile}\ \isavar{a}\ \isactrlbold {\isacharequal}{\kern0pt}\ \isactrlbold n{\isadigit{0}}\ {\isasymLongrightarrow}\ \isavar{{\isasymGamma}}\ {\isasymturnstile}\ \isactrlbold {\isasymnot}\isavar{a}}%
}%
\SNIP{Hybrids-Paper-Statements:thm:ir-false-eqI+2-0}{%
\isakeywordONE{thm}\isamarkupfalse%
\ ir{\isacharunderscore}{\kern0pt}false{\isacharunderscore}{\kern0pt}eqI%
\isanewline%
}%
\SNIP{Hybrids-Paper-Statements:thm:ir-false-eqI+2-1}{%
\isa{\isavar{{\isasymGamma}}\ {\isasymturnstile}\ \isactrlbold {\isasymnot}\isavar{a}\ {\isasymLongrightarrow}\ \isavar{{\isasymGamma}}\ {\isasymturnstile}\ \isavar{a}\ \isactrlbold {\isacharequal}{\kern0pt}\ \isactrlbold n{\isadigit{0}}}%
}%
\SNIP{Hybrids-Paper-Statements:context:gcalc+2-0}{%
\isakeywordONE{context}\isamarkupfalse%
\ gcalc%
}%
\SNIP{Hybrids-Paper-Statements:thm:ir-false-eqE+3-0}{%
\isakeywordONE{thm}\isamarkupfalse%
\ ir{\isacharunderscore}{\kern0pt}false{\isacharunderscore}{\kern0pt}eqE%
\isanewline%
}%
\SNIP{Hybrids-Paper-Statements:thm:ir-false-eqE+3-1}{%
\isa{\isavar{{\isasymGamma}}\ {\isasymturnstile}\ \isavar{a}\ \isactrlbold {\isacharequal}{\kern0pt}\ \isactrlbold n{\isadigit{0}}\ {\isasymLongrightarrow}\ \isavar{{\isasymGamma}}\ {\isasymturnstile}\ \isactrlbold {\isasymnot}\isavar{a}}%
}%
\SNIP{Hybrids-Paper-Statements:thm:ir-false-eqI+3-0}{%
\isakeywordONE{thm}\isamarkupfalse%
\ ir{\isacharunderscore}{\kern0pt}false{\isacharunderscore}{\kern0pt}eqI%
\isanewline%
}%
\SNIP{Hybrids-Paper-Statements:thm:ir-false-eqI+3-1}{%
\isa{\isavar{{\isasymGamma}}\ {\isasymturnstile}\ \isactrlbold {\isasymnot}\isavar{a}\ {\isasymLongrightarrow}\ \isavar{{\isasymGamma}}\ {\isasymturnstile}\ \isavar{a}\ \isactrlbold {\isacharequal}{\kern0pt}\ \isactrlbold n{\isadigit{0}}}%
}%
\SNIP{Hybrids-Paper-Statements:thm:ir-impI1+1-0}{%
\isakeywordONE{thm}\isamarkupfalse%
\ ir{\isacharunderscore}{\kern0pt}impI{\isadigit{1}}%
\isanewline%
}%
\SNIP{Hybrids-Paper-Statements:thm:ir-impI1+1-1}{%
\isa{{\isasymlbrakk}\isavar{{\isasymGamma}}\ {\isasymturnstile}\ \isactrlbold {\isasymnot}\isavar{a}{\isacharsemicolon}{\kern0pt}\ \isaconst{wft}\ \isavar{c}{\isasymrbrakk}\ {\isasymLongrightarrow}\ \isavar{{\isasymGamma}}\ {\isasymturnstile}\ \isavar{a}\ \isactrlbold {\isasymlongrightarrow}\ \isavar{c}}%
}%
\SNIP{Hybrids-Paper-Statements:thm:ir-impI2+1-0}{%
\isakeywordONE{thm}\isamarkupfalse%
\ ir{\isacharunderscore}{\kern0pt}impI{\isadigit{2}}%
\isanewline%
}%
\SNIP{Hybrids-Paper-Statements:thm:ir-impI2+1-1}{%
\isa{{\isasymlbrakk}\isavar{{\isasymGamma}}\ {\isasymturnstile}\ \isavar{c}{\isacharsemicolon}{\kern0pt}\ \isaconst{wft}\ \isavar{a}{\isasymrbrakk}\ {\isasymLongrightarrow}\ \isavar{{\isasymGamma}}\ {\isasymturnstile}\ \isavar{a}\ \isactrlbold {\isasymlongrightarrow}\ \isavar{c}}%
}%
\SNIP{Hybrids-Paper-Statements:context:gcalc-sig-0}{%
\isakeywordONE{context}\isamarkupfalse%
\ gcalc{\isacharunderscore}{\kern0pt}sig%
}%
\SNIP{Hybrids-Paper-Statements:thm:ir-false-eqE+4-0}{%
\isakeywordONE{thm}\isamarkupfalse%
\ ir{\isacharunderscore}{\kern0pt}false{\isacharunderscore}{\kern0pt}eqE%
\isanewline%
}%
\SNIP{Hybrids-Paper-Statements:thm:ir-false-eqE+4-1}{%
\isa{\isavar{{\isasymGamma}}\ {\isasymturnstile}\ \isavar{a}\ \isactrlbold {\isacharequal}{\kern0pt}\ \isactrlbold n{\isadigit{0}}\ {\isasymLongrightarrow}\ \isavar{{\isasymGamma}}\ {\isasymturnstile}\ \isactrlbold {\isasymnot}\isavar{a}}%
}%
\SNIP{Hybrids-Paper-Statements:thm:ir-false-eqI+4-0}{%
\isakeywordONE{thm}\isamarkupfalse%
\ ir{\isacharunderscore}{\kern0pt}false{\isacharunderscore}{\kern0pt}eqI%
\isanewline%
}%
\SNIP{Hybrids-Paper-Statements:thm:ir-false-eqI+4-1}{%
\isa{\isavar{{\isasymGamma}}\ {\isasymturnstile}\ \isactrlbold {\isasymnot}\isavar{a}\ {\isasymLongrightarrow}\ \isavar{{\isasymGamma}}\ {\isasymturnstile}\ \isavar{a}\ \isactrlbold {\isacharequal}{\kern0pt}\ \isactrlbold n{\isadigit{0}}}%
}%
\SNIP{Hybrids-Paper-Statements:thm:ir-impI1+2-0}{%
\isakeywordONE{thm}\isamarkupfalse%
\ ir{\isacharunderscore}{\kern0pt}impI{\isadigit{1}}%
\isanewline%
}%
\SNIP{Hybrids-Paper-Statements:thm:ir-impI1+2-1}{%
\isa{{\isasymlbrakk}\isavar{{\isasymGamma}}\ {\isasymturnstile}\ \isactrlbold {\isasymnot}\isavar{a}{\isacharsemicolon}{\kern0pt}\ \isafree{W}\ \isavar{c}{\isasymrbrakk}\ {\isasymLongrightarrow}\ \isavar{{\isasymGamma}}\ {\isasymturnstile}\ \isavar{a}\ \isactrlbold {\isasymlongrightarrow}\ \isavar{c}}%
}%
\SNIP{Hybrids-Paper-Statements:thm:ir-impI2+2-0}{%
\isakeywordONE{thm}\isamarkupfalse%
\ ir{\isacharunderscore}{\kern0pt}impI{\isadigit{2}}%
\isanewline%
}%
\SNIP{Hybrids-Paper-Statements:thm:ir-impI2+2-1}{%
\isa{{\isasymlbrakk}\isavar{{\isasymGamma}}\ {\isasymturnstile}\ \isavar{c}{\isacharsemicolon}{\kern0pt}\ \isafree{W}\ \isavar{a}{\isasymrbrakk}\ {\isasymLongrightarrow}\ \isavar{{\isasymGamma}}\ {\isasymturnstile}\ \isavar{a}\ \isactrlbold {\isasymlongrightarrow}\ \isavar{c}}%
}%
\SNIP{Hybrids-Paper-Statements:context:pga-0}{%
\isakeywordONE{context}\isamarkupfalse%
\ pga%
}%
\SNIP{Hybrids-Paper-Statements:thm:ir-false-eqE+5-0}{%
\isakeywordONE{thm}\isamarkupfalse%
\ ir{\isacharunderscore}{\kern0pt}false{\isacharunderscore}{\kern0pt}eqE%
\isanewline%
}%
\SNIP{Hybrids-Paper-Statements:thm:ir-false-eqE+5-1}{%
\isa{\isavar{{\isasymGamma}}\ {\isasymturnstile}\ \isavar{a}\ \isactrlbold {\isacharequal}{\kern0pt}\ \isactrlbold n{\isadigit{0}}\ {\isasymLongrightarrow}\ \isavar{{\isasymGamma}}\ {\isasymturnstile}\ \isactrlbold {\isasymnot}\isavar{a}}%
}%
\SNIP{Hybrids-Paper-Statements:thm:ir-false-eqI+5-0}{%
\isakeywordONE{thm}\isamarkupfalse%
\ ir{\isacharunderscore}{\kern0pt}false{\isacharunderscore}{\kern0pt}eqI%
\isanewline%
}%
\SNIP{Hybrids-Paper-Statements:thm:ir-false-eqI+5-1}{%
\isa{\isavar{{\isasymGamma}}\ {\isasymturnstile}\ \isactrlbold {\isasymnot}\isavar{a}\ {\isasymLongrightarrow}\ \isavar{{\isasymGamma}}\ {\isasymturnstile}\ \isavar{a}\ \isactrlbold {\isacharequal}{\kern0pt}\ \isactrlbold n{\isadigit{0}}}%
}%
\SNIP{Hybrids-Paper-Statements:thm:n2pr-trmNegI+1-0}{%
\isakeywordONE{thm}\isamarkupfalse%
\ n{\isadigit{2}}pr{\isacharunderscore}{\kern0pt}trmNegI%
\isanewline%
}%
\SNIP{Hybrids-Paper-Statements:thm:n2pr-trmNegI+1-1}{%
\isa{\isaconst{n{\isadigit{2}}pr}\ {\isacharparenleft}{\kern0pt}{\isasymlambda}\isabound{x}\ \isabound{y}{\isachardot}{\kern0pt}\ {\isasymlbrace}\isavar{a}\ \isabound{x}\ \isabound{y}{\isasymrbrace}{\isacharparenright}{\kern0pt}\ {\isasymLongrightarrow}\ \isaconst{n{\isadigit{2}}pr}\ {\isacharparenleft}{\kern0pt}{\isasymlambda}\isabound{x}\ \isabound{y}{\isachardot}{\kern0pt}\ {\isasymlbrace}\isactrlbold {\isasymnot}\isavar{a}\ \isabound{x}\ \isabound{y}{\isasymrbrace}{\isacharparenright}{\kern0pt}}%
}%
\SNIP{Hybrids-Paper-Statements:context:gd-imp-0}{%
\isakeywordONE{context}\isamarkupfalse%
\ gd{\isacharunderscore}{\kern0pt}imp%
}%
\SNIP{Hybrids-Paper-Statements:thm:ir-impI1+3-0}{%
\isakeywordONE{thm}\isamarkupfalse%
\ ir{\isacharunderscore}{\kern0pt}impI{\isadigit{1}}%
\isanewline%
}%
\SNIP{Hybrids-Paper-Statements:thm:ir-impI1+3-1}{%
\isa{{\isasymlbrakk}\isavar{{\isasymGamma}}\ {\isasymturnstile}\ \isavar{a}\ \isactrlbold F{\isacharsemicolon}{\kern0pt}\ \isafree{wff}\ \isavar{b}{\isasymrbrakk}\ {\isasymLongrightarrow}\ \isavar{{\isasymGamma}}\ {\isasymturnstile}\ \isavar{a}\ \isactrlbold {\isasymlongrightarrow}\ \isavar{b}\ \isactrlbold T}%
}%
\SNIP{Hybrids-Paper-Statements:thm:ir-impI2+3-0}{%
\isakeywordONE{thm}\isamarkupfalse%
\ ir{\isacharunderscore}{\kern0pt}impI{\isadigit{2}}%
\isanewline%
}%
\SNIP{Hybrids-Paper-Statements:thm:ir-impI2+3-1}{%
\isa{{\isasymlbrakk}\isavar{{\isasymGamma}}\ {\isasymturnstile}\ \isavar{b}\ \isactrlbold T{\isacharsemicolon}{\kern0pt}\ \isafree{wff}\ \isavar{a}{\isasymrbrakk}\ {\isasymLongrightarrow}\ \isavar{{\isasymGamma}}\ {\isasymturnstile}\ \isavar{a}\ \isactrlbold {\isasymlongrightarrow}\ \isavar{b}\ \isactrlbold T}%
}%
\SNIP{Hybrids-Paper-Statements:setup:8aee8f4e5871446c+3-0-0}{%
hps{\isacharunderscore}{\kern0pt}prefer\ {\isacharbrackleft}{\kern0pt}{\isachardoublequote}{\kern0pt}gma{\isacharunderscore}{\kern0pt}ex{\isacharunderscore}{\kern0pt}A{\isadigit{0}}{\isachardoublequote}{\kern0pt}{\isacharcomma}{\kern0pt}\ {\isachardoublequote}{\kern0pt}gpg{\isacharunderscore}{\kern0pt}ctl{\isacharunderscore}{\kern0pt}idf{\isachardoublequote}{\kern0pt}{\isacharcomma}{\kern0pt}\ {\isachardoublequote}{\kern0pt}gpg{\isacharunderscore}{\kern0pt}ctl{\isacharunderscore}{\kern0pt}PiNN{\isachardoublequote}{\kern0pt}{\isacharbrackright}{\kern0pt}%
}%
\SNIP{Hybrids-Paper-Statements:setup:8aee8f4e5871446c+3-0}{%
\isakeywordONE{setup}\isamarkupfalse%
\ {\Cartouche{Hybrids-Paper-Statements:setup:8aee8f4e5871446c+3}{0}{0}}%
\endisatagML
{\isafoldML}%
\isadelimML%
}%
\SNIP{Hybrids-Paper-Statements:context:fo-struct-nind-0}{%
\isakeywordONE{context}\isamarkupfalse%
\ fo{\isacharunderscore}{\kern0pt}struct{\isacharunderscore}{\kern0pt}nind%
}%
\SNIP{Hybrids-Paper-Statements:thm:At-dec-0}{%
\isakeywordONE{thm}\isamarkupfalse%
\ At{\isacharunderscore}{\kern0pt}dec%
\isanewline%
}%
\SNIP{Hybrids-Paper-Statements:thm:At-dec-1}{%
\isa{{\isasymlbrakk}\isaconst{wfcW}\ \isafree{W}\ \isavar{{\isasymGamma}}{\isacharsemicolon}{\kern0pt}\ \isavar{{\isasymGamma}}\ {\isasymturnstile}\ \isavar{c}\ \isactrlbold N{\isacharsemicolon}{\kern0pt}\ \isaconst{wft}\ \isavar{c}{\isacharsemicolon}{\kern0pt}\ \isavar{{\isasymGamma}}\ {\isasymturnstile}\ \isafree{Dm}\ \isavar{e}{\isasymrbrakk}\ {\isasymLongrightarrow}\ \isavar{{\isasymGamma}}\ {\isasymturnstile}\ \isafree{At}\ \isavar{c}\ \isavar{e}\ \isactrlbold B}%
}%
\SNIP{Hybrids-Paper-Statements:thm:Q-dec-0}{%
\isakeywordONE{thm}\isamarkupfalse%
\ Q{\isacharunderscore}{\kern0pt}dec%
\isanewline%
}%
\SNIP{Hybrids-Paper-Statements:thm:Q-dec-1}{%
\isa{\isavar{{\isasymGamma}}\ {\isasymturnstile}\ \isafree{Qf}\ {\isacharparenleft}{\kern0pt}\isactrlbold {\isasymlambda}{\isacharparenleft}{\kern0pt}{\isacharparenleft}{\kern0pt}{\isasymupharpoonleft}\isavar{f}{\isacharparenright}{\kern0pt}\ \isactrlbold {\isasymcdot}\ \isactrlbold v\isactrlsub {\isadigit{0}}\ \isactrlbold B{\isacharparenright}{\kern0pt}{\isacharparenright}{\kern0pt}\ {\isasymLongrightarrow}\ \isavar{{\isasymGamma}}\ {\isasymturnstile}\ \isafree{Qf}\ \isavar{f}\ \isactrlbold B}%
}%
\SNIP{Hybrids-Paper-Statements:thm:cz-NT-E-0}{%
\isakeywordONE{thm}\isamarkupfalse%
\ cz{\isacharunderscore}{\kern0pt}NT{\isacharunderscore}{\kern0pt}E%
\isanewline%
}%
\SNIP{Hybrids-Paper-Statements:thm:cz-NT-E-1}{%
\isa{{\isasymlbrakk}\isavar{{\isasymGamma}}\ {\isasymturnstile}\ \isaconst{cz{\isacharunderscore}{\kern0pt}NT}\ \isactrlbold {\isasymcdot}\ \isavar{j}{\isacharsemicolon}{\kern0pt}\ \isaconst{wft}\ \isavar{j}{\isacharsemicolon}{\kern0pt}\ \isavar{{\isasymGamma}}\ {\isasymturnstile}\ \isafree{Dm}\ \isavar{e}{\isacharsemicolon}{\kern0pt}\ \isavar{{\isasymGamma}}\ {\isasymturnstile}\ \isaconst{cz{\isacharunderscore}{\kern0pt}SatL}\ {\isacharparenleft}{\kern0pt}\isaconst{rga{\isachardot}{\kern0pt}cpFst}\ \isavar{j}{\isacharparenright}{\kern0pt}\ \isavar{e}{\isasymrbrakk}\ {\isasymLongrightarrow}\ \isavar{{\isasymGamma}}\ {\isasymturnstile}\ \isaconst{zsx{\isacharunderscore}{\kern0pt}Sat}\ {\isacharparenleft}{\kern0pt}\isaconst{rga{\isachardot}{\kern0pt}cpSnd}\ \isavar{j}{\isacharparenright}{\kern0pt}\ \isavar{e}}%
}%
\SNIP{Hybrids-Paper-Statements:thm:cz-NT-I-0}{%
\isakeywordONE{thm}\isamarkupfalse%
\ cz{\isacharunderscore}{\kern0pt}NT{\isacharunderscore}{\kern0pt}I%
\isanewline%
}%
\SNIP{Hybrids-Paper-Statements:thm:cz-NT-I-1}{%
\isa{{\isasymlbrakk}\isaconst{wfcW}\ \isafree{W}\ \isavar{{\isasymGamma}}{\isacharsemicolon}{\kern0pt}\ \isavar{{\isasymGamma}}\ {\isasymturnstile}\ \isavar{j}\ \isactrlbold N{\isacharsemicolon}{\kern0pt}\ \isaconst{wft}\ \isavar{j}{\isacharsemicolon}{\kern0pt}\ {\isasymAnd}\isabound{{\isasymDelta}}\ \isabound{e}{\isachardot}{\kern0pt}\ {\isasymlbrakk}\isaconst{wfcW}\ \isafree{W}\ \isabound{{\isasymDelta}}{\isacharsemicolon}{\kern0pt}\ {\isasymAnd}\isabound{{\isasymphi}}{\isachardot}{\kern0pt}\ \isavar{{\isasymGamma}}\ {\isasymturnstile}\ \isabound{{\isasymphi}}\ {\isasymLongrightarrow}\ \isabound{{\isasymDelta}}\ {\isasymturnstile}\ \isabound{{\isasymphi}}{\isacharsemicolon}{\kern0pt}\ \isabound{{\isasymDelta}}\ {\isasymturnstile}\ \isafree{Dm}\ \isabound{e}{\isacharsemicolon}{\kern0pt}\ \isabound{{\isasymDelta}}\ {\isasymturnstile}\ \isaconst{cz{\isacharunderscore}{\kern0pt}SatL}\ {\isacharparenleft}{\kern0pt}\isaconst{rga{\isachardot}{\kern0pt}cpFst}\ \isavar{j}{\isacharparenright}{\kern0pt}\ \isabound{e}{\isasymrbrakk}\ {\isasymLongrightarrow}\ \isabound{{\isasymDelta}}\ {\isasymturnstile}\ \isaconst{zsx{\isacharunderscore}{\kern0pt}Sat}\ {\isacharparenleft}{\kern0pt}\isaconst{rga{\isachardot}{\kern0pt}cpSnd}\ \isavar{j}{\isacharparenright}{\kern0pt}\ \isabound{e}{\isasymrbrakk}\ {\isasymLongrightarrow}\ \isavar{{\isasymGamma}}\ {\isasymturnstile}\ \isaconst{cz{\isacharunderscore}{\kern0pt}NT}\ \isactrlbold {\isasymcdot}\ \isavar{j}}%
}%
\SNIP{Hybrids-Paper-Statements:thm:cz-SatL-dec-0}{%
\isakeywordONE{thm}\isamarkupfalse%
\ cz{\isacharunderscore}{\kern0pt}SatL{\isacharunderscore}{\kern0pt}dec%
\isanewline%
}%
\SNIP{Hybrids-Paper-Statements:thm:cz-SatL-dec-1}{%
\isa{{\isasymlbrakk}\isaconst{wfcW}\ \isafree{W}\ \isavar{{\isasymGamma}}{\isacharsemicolon}{\kern0pt}\ \isavar{{\isasymGamma}}\ {\isasymturnstile}\ \isavar{l}\ \isactrlbold N{\isacharsemicolon}{\kern0pt}\ \isaconst{wft}\ \isavar{l}{\isacharsemicolon}{\kern0pt}\ \isavar{{\isasymGamma}}\ {\isasymturnstile}\ \isafree{Dm}\ \isavar{e}{\isasymrbrakk}\ {\isasymLongrightarrow}\ \isavar{{\isasymGamma}}\ {\isasymturnstile}\ \isaconst{cz{\isacharunderscore}{\kern0pt}SatL}\ \isavar{l}\ \isavar{e}\ \isactrlbold B}%
}%
\SNIP{Hybrids-Paper-Statements:thm:cz-Sat-lem-0}{%
\isakeywordONE{thm}\isamarkupfalse%
\ cz{\isacharunderscore}{\kern0pt}Sat{\isacharunderscore}{\kern0pt}lem%
\isanewline%
}%
\SNIP{Hybrids-Paper-Statements:thm:cz-Sat-lem-1}{%
\isa{{\isasymlbrakk}\isaconst{wfcW}\ \isafree{W}\ \isavar{{\isasymGamma}}{\isacharsemicolon}{\kern0pt}\ \isavar{{\isasymGamma}}\ {\isasymturnstile}\ \isavar{c}\ \isactrlbold N{\isacharsemicolon}{\kern0pt}\ \isaconst{wft}\ \isavar{c}{\isacharsemicolon}{\kern0pt}\ \isavar{{\isasymGamma}}\ {\isasymturnstile}\ \isafree{Dm}\ \isavar{e}{\isasymrbrakk}\ {\isasymLongrightarrow}\ \isavar{{\isasymGamma}}\ {\isasymturnstile}\ \isaconst{zsx{\isacharunderscore}{\kern0pt}Sat}\ {\isacharparenleft}{\kern0pt}\isaconst{rga{\isachardot}{\kern0pt}mkOrS}\ \isavar{c}\ {\isacharparenleft}{\kern0pt}\isaconst{rga{\isachardot}{\kern0pt}mkNegS}\ \isavar{c}{\isacharparenright}{\kern0pt}{\isacharparenright}{\kern0pt}\ \isavar{e}}%
}%
\SNIP{Hybrids-Paper-Statements:thm:cz-arm-disjE-0}{%
\isakeywordONE{thm}\isamarkupfalse%
\ cz{\isacharunderscore}{\kern0pt}arm{\isacharunderscore}{\kern0pt}disjE%
\isanewline%
}%
\SNIP{Hybrids-Paper-Statements:thm:cz-arm-disjE-1}{%
\isa{\isaconst{gfold{\isacharunderscore}{\kern0pt}snd}\ \isavar{Gk}\ \isaconst{cz{\isacharunderscore}{\kern0pt}NT}\ \isavar{Dt}\ \isaconst{rga{\isachardot}{\kern0pt}cz{\isacharunderscore}{\kern0pt}disjEIdx}}%
}%
\SNIP{Hybrids-Paper-Statements:thm:cz-arm-disjI1-0}{%
\isakeywordONE{thm}\isamarkupfalse%
\ cz{\isacharunderscore}{\kern0pt}arm{\isacharunderscore}{\kern0pt}disjI{\isadigit{1}}%
\isanewline%
}%
\SNIP{Hybrids-Paper-Statements:thm:cz-arm-disjI1-1}{%
\isa{\isaconst{gfold{\isacharunderscore}{\kern0pt}snd}\ \isavar{Gk}\ \isaconst{cz{\isacharunderscore}{\kern0pt}NT}\ \isavar{Dt}\ \isaconst{rga{\isachardot}{\kern0pt}cz{\isacharunderscore}{\kern0pt}disjI{\isadigit{1}}Idx}}%
}%
\SNIP{Hybrids-Paper-Statements:thm:cz-arm-disjI2-0}{%
\isakeywordONE{thm}\isamarkupfalse%
\ cz{\isacharunderscore}{\kern0pt}arm{\isacharunderscore}{\kern0pt}disjI{\isadigit{2}}%
\isanewline%
}%
\SNIP{Hybrids-Paper-Statements:thm:cz-arm-disjI2-1}{%
\isa{\isaconst{gfold{\isacharunderscore}{\kern0pt}snd}\ \isavar{Gk}\ \isaconst{cz{\isacharunderscore}{\kern0pt}NT}\ \isavar{Dt}\ \isaconst{rga{\isachardot}{\kern0pt}cz{\isacharunderscore}{\kern0pt}disjI{\isadigit{2}}Idx}}%
}%
\SNIP{Hybrids-Paper-Statements:thm:cz-arm-dnegE-0}{%
\isakeywordONE{thm}\isamarkupfalse%
\ cz{\isacharunderscore}{\kern0pt}arm{\isacharunderscore}{\kern0pt}dnegE%
\isanewline%
}%
\SNIP{Hybrids-Paper-Statements:thm:cz-arm-dnegE-1}{%
\isa{\isaconst{gfold{\isacharunderscore}{\kern0pt}snd}\ \isavar{Gk}\ \isaconst{cz{\isacharunderscore}{\kern0pt}NT}\ \isavar{Dt}\ \isaconst{rga{\isachardot}{\kern0pt}cz{\isacharunderscore}{\kern0pt}dnegEIdx}}%
}%
\SNIP{Hybrids-Paper-Statements:thm:cz-arm-hyp-0}{%
\isakeywordONE{thm}\isamarkupfalse%
\ cz{\isacharunderscore}{\kern0pt}arm{\isacharunderscore}{\kern0pt}hyp%
\isanewline%
}%
\SNIP{Hybrids-Paper-Statements:thm:cz-arm-hyp-1}{%
\isa{\isaconst{gfold{\isacharunderscore}{\kern0pt}snd}\ \isavar{Gk}\ \isaconst{cz{\isacharunderscore}{\kern0pt}NT}\ \isavar{Dt}\ \isaconst{rga{\isachardot}{\kern0pt}cz{\isacharunderscore}{\kern0pt}hypIdx}}%
}%
\SNIP{Hybrids-Paper-Statements:thm:cz-arm-negI-0}{%
\isakeywordONE{thm}\isamarkupfalse%
\ cz{\isacharunderscore}{\kern0pt}arm{\isacharunderscore}{\kern0pt}negI%
\isanewline%
}%
\SNIP{Hybrids-Paper-Statements:thm:cz-arm-negI-1}{%
\isa{\isaconst{gfold{\isacharunderscore}{\kern0pt}snd}\ \isavar{Gk}\ \isaconst{cz{\isacharunderscore}{\kern0pt}NT}\ \isavar{Dt}\ \isaconst{rga{\isachardot}{\kern0pt}cz{\isacharunderscore}{\kern0pt}negIIdx}}%
}%
\SNIP{Hybrids-Paper-Statements:thm:cz-arm-pay-0}{%
\isakeywordONE{thm}\isamarkupfalse%
\ cz{\isacharunderscore}{\kern0pt}arm{\isacharunderscore}{\kern0pt}pay%
\isanewline%
}%
\SNIP{Hybrids-Paper-Statements:thm:cz-arm-pay-1}{%
\isa{\isaconst{gfold{\isacharunderscore}{\kern0pt}snd}\ \isavar{Gk}\ \isaconst{cz{\isacharunderscore}{\kern0pt}NT}\ \isavar{Dt}\ \isaconst{rga{\isachardot}{\kern0pt}cz{\isacharunderscore}{\kern0pt}payIdx}}%
}%
\SNIP{Hybrids-Paper-Statements:thm:cz-arm-wk1-0}{%
\isakeywordONE{thm}\isamarkupfalse%
\ cz{\isacharunderscore}{\kern0pt}arm{\isacharunderscore}{\kern0pt}wk{\isadigit{1}}%
\isanewline%
}%
\SNIP{Hybrids-Paper-Statements:thm:cz-arm-wk1-1}{%
\isa{\isaconst{gfold{\isacharunderscore}{\kern0pt}snd}\ \isavar{Gk}\ \isaconst{cz{\isacharunderscore}{\kern0pt}NT}\ \isavar{Dt}\ \isaconst{rga{\isachardot}{\kern0pt}cz{\isacharunderscore}{\kern0pt}wk{\isadigit{1}}Idx}}%
}%
\SNIP{Hybrids-Paper-Statements:thm:cz-tbl-ConG-0}{%
\isakeywordONE{thm}\isamarkupfalse%
\ cz{\isacharunderscore}{\kern0pt}tbl{\isacharunderscore}{\kern0pt}ConG%
\isanewline%
}%
\SNIP{Hybrids-Paper-Statements:thm:cz-tbl-ConG-1}{%
\isa{{\isasymlbrakk}{\isasymAnd}\isabound{E}{\isachardot}{\kern0pt}\ \isabound{E}\ {\isasymin}\ \isaconst{set}\ \isavar{Es}\ {\isasymLongrightarrow}\ \isaconst{gfold{\isacharunderscore}{\kern0pt}snd}\ {\isasymemptyset}\ \isaconst{cz{\isacharunderscore}{\kern0pt}NT}\ {\isacharparenleft}{\kern0pt}\isaconst{rga{\isachardot}{\kern0pt}drvChkIdxG}\ \isavar{Es}{\isacharparenright}{\kern0pt}\ \isabound{E}{\isacharsemicolon}{\kern0pt}\ \isaconst{Syntax{\isacharunderscore}{\kern0pt}Term{\isachardot}{\kern0pt}closed}\ \isavar{bad}{\isacharsemicolon}{\kern0pt}\ \isaconst{wft}\ \isavar{bad}{\isacharsemicolon}{\kern0pt}\ {\isasymemptyset}\ {\isasymturnstile}\ \isavar{bad}\ \isactrlbold N{\isacharsemicolon}{\kern0pt}\ {\isasymAnd}\isabound{{\isasymTheta}}\ \isabound{j}{\isachardot}{\kern0pt}\ {\isasymlbrakk}\isaconst{wfcW}\ \isafree{W}\ \isabound{{\isasymTheta}}{\isacharsemicolon}{\kern0pt}\ {\isasymAnd}\isabound{{\isasymphi}}{\isachardot}{\kern0pt}\ {\isasymemptyset}\ {\isasymturnstile}\ \isabound{{\isasymphi}}\ {\isasymLongrightarrow}\ \isabound{{\isasymTheta}}\ {\isasymturnstile}\ \isabound{{\isasymphi}}{\isacharsemicolon}{\kern0pt}\ \isaconst{wft}\ \isabound{j}{\isacharsemicolon}{\kern0pt}\ \isabound{{\isasymTheta}}\ {\isasymturnstile}\ \isabound{j}\ \isactrlbold N{\isacharsemicolon}{\kern0pt}\ \isabound{{\isasymTheta}}\ {\isasymturnstile}\ \isaconst{rga{\isachardot}{\kern0pt}cmp}\ \isaconst{rga{\isachardot}{\kern0pt}length{\isacharunderscore}{\kern0pt}encIdx}\ \isactrlbold {\isasymcdot}\ \isaconst{rga{\isachardot}{\kern0pt}cpFst}\ \isabound{j}\ \isactrlbold {\isasymcdot}\ \isaconst{rga{\isachardot}{\kern0pt}cpFst}\ \isabound{j}\ \isactrlbold {\isacharequal}{\kern0pt}\ \isactrlbold {\isadigit{0}}{\isacharsemicolon}{\kern0pt}\ \isabound{{\isasymTheta}}\ {\isasymturnstile}\ \isaconst{rga{\isachardot}{\kern0pt}cpSnd}\ \isabound{j}\ \isactrlbold {\isacharequal}{\kern0pt}\ \isavar{bad}{\isacharsemicolon}{\kern0pt}\ \isabound{{\isasymTheta}}\ {\isasymturnstile}\ \isaconst{cz{\isacharunderscore}{\kern0pt}NT}\ \isactrlbold {\isasymcdot}\ \isabound{j}{\isasymrbrakk}\ {\isasymLongrightarrow}\ \isabound{{\isasymTheta}}\ {\isasymturnstile}\ \isactrlbold S\ \isactrlbold {\isadigit{0}}\ \isactrlbold {\isacharequal}{\kern0pt}\ \isactrlbold {\isadigit{0}}{\isasymrbrakk}\ {\isasymLongrightarrow}\ {\isasymemptyset}\ {\isasymturnstile}\ \isaconst{rga{\isachardot}{\kern0pt}ConOf}\ {\isacharparenleft}{\kern0pt}\isaconst{rga{\isachardot}{\kern0pt}iChkD}\ {\isacharparenleft}{\kern0pt}\isaconst{rga{\isachardot}{\kern0pt}drvChkIdxG}\ \isavar{Es}{\isacharparenright}{\kern0pt}{\isacharparenright}{\kern0pt}\ \isavar{bad}}%
}%
\SNIP{Hybrids-Paper-Statements:thm:zsx-TOT-0}{%
\isakeywordONE{thm}\isamarkupfalse%
\ zsx{\isacharunderscore}{\kern0pt}TOT%
\isanewline%
}%
\SNIP{Hybrids-Paper-Statements:thm:zsx-TOT-1}{%
\isa{{\isasymlbrakk}\isaconst{wfcW}\ \isafree{W}\ \isavar{{\isasymGamma}}{\isacharsemicolon}{\kern0pt}\ \isavar{{\isasymGamma}}\ {\isasymturnstile}\ \isavar{c}\ \isactrlbold N{\isacharsemicolon}{\kern0pt}\ \isaconst{wft}\ \isavar{c}{\isacharsemicolon}{\kern0pt}\ \isavar{{\isasymGamma}}\ {\isasymturnstile}\ \isafree{Dm}\ \isavar{e}{\isasymrbrakk}\ {\isasymLongrightarrow}\ \isavar{{\isasymGamma}}\ {\isasymturnstile}\ \isaconst{zsx{\isacharunderscore}{\kern0pt}Sat}\ \isavar{c}\ \isavar{e}\ \isactrlbold B}%
}%
\SNIP{Hybrids-Paper-Statements:thm:satx-All-J-0}{%
\isakeywordONE{thm}\isamarkupfalse%
\ satx{\isacharunderscore}{\kern0pt}All{\isacharunderscore}{\kern0pt}J%
\isanewline%
}%
\SNIP{Hybrids-Paper-Statements:thm:satx-All-J-1}{%
\isa{\isaconst{wfcW}\ \isafree{W}\ \isavar{{\isasymGamma}}\ {\isasymLongrightarrow}\ \isavar{{\isasymGamma}}\ {\isasymturnstile}\ \isaconst{satx{\isacharunderscore}{\kern0pt}axAll}}%
}%
\SNIP{Hybrids-Paper-Statements:thm:satx-All-body-0}{%
\isakeywordONE{thm}\isamarkupfalse%
\ satx{\isacharunderscore}{\kern0pt}All{\isacharunderscore}{\kern0pt}body%
\isanewline%
}%
\SNIP{Hybrids-Paper-Statements:thm:satx-All-body-1}{%
\isa{{\isasymlbrakk}\isaconst{wfcW}\ \isafree{W}\ \isavar{{\isasymDelta}}{\isacharsemicolon}{\kern0pt}\ \isavar{{\isasymDelta}}\ {\isasymturnstile}\ \isavar{d}\ \isactrlbold N{\isacharsemicolon}{\kern0pt}\ \isaconst{wft}\ \isavar{d}{\isacharsemicolon}{\kern0pt}\ \isavar{{\isasymDelta}}\ {\isasymturnstile}\ \isafree{Dm}\ \isavar{x}{\isasymrbrakk}\ {\isasymLongrightarrow}\ \isavar{{\isasymDelta}}\ {\isasymturnstile}\ \isaconst{satx{\isacharunderscore}{\kern0pt}iff}\ {\isacharparenleft}{\kern0pt}\isaconst{zsx{\isacharunderscore}{\kern0pt}Sat}\ {\isacharparenleft}{\kern0pt}\isaconst{rga{\isachardot}{\kern0pt}zsx{\isacharunderscore}{\kern0pt}mkAll}\ \isavar{d}{\isacharparenright}{\kern0pt}\ \isavar{x}{\isacharparenright}{\kern0pt}\ {\isacharparenleft}{\kern0pt}\isafree{Qf}\ {\isacharparenleft}{\kern0pt}\isactrlbold {\isasymlambda}\isaconst{zsx{\isacharunderscore}{\kern0pt}Sat}\ {\isacharparenleft}{\kern0pt}{\isasymupharpoonleft}\isavar{d}{\isacharparenright}{\kern0pt}\ {\isacharparenleft}{\kern0pt}\isafree{Ep}\ \isactrlbold v\isactrlsub {\isadigit{0}}\ {\isacharparenleft}{\kern0pt}{\isasymupharpoonleft}\isavar{x}{\isacharparenright}{\kern0pt}{\isacharparenright}{\kern0pt}{\isacharparenright}{\kern0pt}{\isacharparenright}{\kern0pt}}%
}%
\SNIP{Hybrids-Paper-Statements:thm:satx-Neg-J-0}{%
\isakeywordONE{thm}\isamarkupfalse%
\ satx{\isacharunderscore}{\kern0pt}Neg{\isacharunderscore}{\kern0pt}J%
\isanewline%
}%
\SNIP{Hybrids-Paper-Statements:thm:satx-Neg-J-1}{%
\isa{\isaconst{wfcW}\ \isafree{W}\ \isavar{{\isasymGamma}}\ {\isasymLongrightarrow}\ \isavar{{\isasymGamma}}\ {\isasymturnstile}\ \isaconst{satx{\isacharunderscore}{\kern0pt}axNeg}}%
}%
\SNIP{Hybrids-Paper-Statements:thm:satx-Or-J-0}{%
\isakeywordONE{thm}\isamarkupfalse%
\ satx{\isacharunderscore}{\kern0pt}Or{\isacharunderscore}{\kern0pt}J%
\isanewline%
}%
\SNIP{Hybrids-Paper-Statements:thm:satx-Or-J-1}{%
\isa{\isaconst{wfcW}\ \isafree{W}\ \isavar{{\isasymGamma}}\ {\isasymLongrightarrow}\ \isavar{{\isasymGamma}}\ {\isasymturnstile}\ \isaconst{satx{\isacharunderscore}{\kern0pt}axOr}}%
}%
\SNIP{Hybrids-Paper-Statements:thm:zsx-Mt-E-0}{%
\isakeywordONE{thm}\isamarkupfalse%
\ zsx{\isacharunderscore}{\kern0pt}Mt{\isacharunderscore}{\kern0pt}E%
\isanewline%
}%
\SNIP{Hybrids-Paper-Statements:thm:zsx-Mt-E-1}{%
\isa{{\isasymlbrakk}\isavar{{\isasymGamma}}\ {\isasymturnstile}\ \isaconst{zsx{\isacharunderscore}{\kern0pt}Mt}\ \isavar{n}{\isacharsemicolon}{\kern0pt}\ \isavar{{\isasymGamma}}\ {\isasymturnstile}\ \isavar{d}\ \isactrlbold N{\isacharsemicolon}{\kern0pt}\ \isavar{{\isasymGamma}}\ {\isasymturnstile}\ \isaconst{rga{\isachardot}{\kern0pt}gapSub}\ \isavar{d}\ \isavar{n}\ \isactrlbold {\isacharequal}{\kern0pt}\ \isactrlbold {\isadigit{0}}{\isacharsemicolon}{\kern0pt}\ \isavar{{\isasymGamma}}\ {\isasymturnstile}\ \isafree{Dm}\ \isavar{e}{\isasymrbrakk}\ {\isasymLongrightarrow}\ \isavar{{\isasymGamma}}\ {\isasymturnstile}\ \isaconst{zsx{\isacharunderscore}{\kern0pt}Sat}\ \isavar{d}\ \isavar{e}\ \isactrlbold B}%
}%
\SNIP{Hybrids-Paper-Statements:thm:zsx-Mt-I-0}{%
\isakeywordONE{thm}\isamarkupfalse%
\ zsx{\isacharunderscore}{\kern0pt}Mt{\isacharunderscore}{\kern0pt}I%
\isanewline%
}%
\SNIP{Hybrids-Paper-Statements:thm:zsx-Mt-I-1}{%
\isa{{\isasymlbrakk}\isaconst{wfcW}\ \isafree{W}\ \isavar{{\isasymGamma}}{\isacharsemicolon}{\kern0pt}\ \isavar{{\isasymGamma}}\ {\isasymturnstile}\ \isavar{n}\ \isactrlbold N{\isacharsemicolon}{\kern0pt}\ \isaconst{wft}\ \isavar{n}{\isacharsemicolon}{\kern0pt}\ {\isasymAnd}\isabound{{\isasymDelta}}\ \isabound{j}\ \isabound{e}{\isachardot}{\kern0pt}\ {\isasymlbrakk}\isaconst{wfcW}\ \isafree{W}\ \isabound{{\isasymDelta}}{\isacharsemicolon}{\kern0pt}\ {\isasymAnd}\isabound{{\isasymphi}}{\isachardot}{\kern0pt}\ \isavar{{\isasymGamma}}\ {\isasymturnstile}\ \isabound{{\isasymphi}}\ {\isasymLongrightarrow}\ \isabound{{\isasymDelta}}\ {\isasymturnstile}\ \isabound{{\isasymphi}}{\isacharsemicolon}{\kern0pt}\ \isaconst{wft}\ \isabound{j}{\isacharsemicolon}{\kern0pt}\ \isabound{{\isasymDelta}}\ {\isasymturnstile}\ \isabound{j}\ \isactrlbold N{\isacharsemicolon}{\kern0pt}\ \isabound{{\isasymDelta}}\ {\isasymturnstile}\ \isaconst{rga{\isachardot}{\kern0pt}gapSub}\ \isabound{j}\ \isavar{n}\ \isactrlbold {\isacharequal}{\kern0pt}\ \isactrlbold {\isadigit{0}}{\isacharsemicolon}{\kern0pt}\ \isabound{{\isasymDelta}}\ {\isasymturnstile}\ \isafree{Dm}\ \isabound{e}{\isasymrbrakk}\ {\isasymLongrightarrow}\ \isabound{{\isasymDelta}}\ {\isasymturnstile}\ \isaconst{zsx{\isacharunderscore}{\kern0pt}Sat}\ \isabound{j}\ \isabound{e}\ \isactrlbold B{\isasymrbrakk}\ {\isasymLongrightarrow}\ \isavar{{\isasymGamma}}\ {\isasymturnstile}\ \isaconst{zsx{\isacharunderscore}{\kern0pt}Mt}\ \isavar{n}}%
}%
\SNIP{Hybrids-Paper-Statements:thm:zsx-Sat-B-of-cl-0}{%
\isakeywordONE{thm}\isamarkupfalse%
\ zsx{\isacharunderscore}{\kern0pt}Sat{\isacharunderscore}{\kern0pt}B{\isacharunderscore}{\kern0pt}of{\isacharunderscore}{\kern0pt}cl%
\isanewline%
}%
\SNIP{Hybrids-Paper-Statements:thm:zsx-Sat-B-of-cl-1}{%
\isa{{\isasymlbrakk}\isavar{{\isasymGamma}}\ {\isasymturnstile}\ \isaconst{zsx{\isacharunderscore}{\kern0pt}cl}\ \isavar{c}\ \isavar{e}\ \isactrlbold B{\isacharsemicolon}{\kern0pt}\ \isafree{W}\ \isavar{c}{\isacharsemicolon}{\kern0pt}\ \isafree{W}\ \isavar{e}{\isasymrbrakk}\ {\isasymLongrightarrow}\ \isavar{{\isasymGamma}}\ {\isasymturnstile}\ \isaconst{zsx{\isacharunderscore}{\kern0pt}Sat}\ \isavar{c}\ \isavar{e}\ \isactrlbold B}%
}%
\SNIP{Hybrids-Paper-Statements:thm:zsx-conv-TB-0}{%
\isakeywordONE{thm}\isamarkupfalse%
\ zsx{\isacharunderscore}{\kern0pt}conv{\isacharunderscore}{\kern0pt}TB%
\isanewline%
}%
\SNIP{Hybrids-Paper-Statements:thm:zsx-conv-TB-1}{%
\isa{{\isasymlbrakk}\isavar{{\isasymGamma}}\ {\isasymturnstile}\ \isavar{q}\ \isactrlbold B{\isacharsemicolon}{\kern0pt}\ \isafree{HS}\ \isavar{p}\ \isavar{q}{\isacharsemicolon}{\kern0pt}\ \isafree{W}\ \isavar{p}{\isasymrbrakk}\ {\isasymLongrightarrow}\ \isavar{{\isasymGamma}}\ {\isasymturnstile}\ \isavar{p}\ \isactrlbold B}%
}%
\SNIP{Hybrids-Paper-Statements:thm:zsx-lt0W-0}{%
\isakeywordONE{thm}\isamarkupfalse%
\ zsx{\isacharunderscore}{\kern0pt}lt{\isadigit{0}}W%
\isanewline%
}%
\SNIP{Hybrids-Paper-Statements:thm:zsx-lt0W-1}{%
\isa{{\isasymlbrakk}\isavar{{\isasymGamma}}\ {\isasymturnstile}\ \isavar{d}\ \isactrlbold N{\isacharsemicolon}{\kern0pt}\ \isavar{{\isasymGamma}}\ {\isasymturnstile}\ \isavar{c}\ \isactrlbold N{\isacharsemicolon}{\kern0pt}\ \isavar{{\isasymGamma}}\ {\isasymturnstile}\ \isaconst{rga{\isachardot}{\kern0pt}gapSub}\ {\isacharparenleft}{\kern0pt}\isactrlbold S\ \isavar{d}{\isacharparenright}{\kern0pt}\ \isavar{c}\ \isactrlbold {\isacharequal}{\kern0pt}\ \isactrlbold {\isadigit{0}}{\isacharsemicolon}{\kern0pt}\ \isavar{{\isasymGamma}}\ {\isasymturnstile}\ \isaconst{rga{\isachardot}{\kern0pt}gapSub}\ \isavar{c}\ \isactrlbold {\isadigit{0}}\ \isactrlbold {\isacharequal}{\kern0pt}\ \isactrlbold {\isadigit{0}}{\isacharsemicolon}{\kern0pt}\ \isaconst{wft}\ \isavar{d}{\isacharsemicolon}{\kern0pt}\ \isaconst{wft}\ \isavar{c}{\isasymrbrakk}\ {\isasymLongrightarrow}\ \isavar{{\isasymGamma}}\ {\isasymturnstile}\ \isactrlbold {\isasymnot}\isaconst{rga{\isachardot}{\kern0pt}gapSub}\ {\isacharparenleft}{\kern0pt}\isactrlbold S\ \isavar{d}{\isacharparenright}{\kern0pt}\ \isactrlbold {\isadigit{0}}\ \isactrlbold {\isacharequal}{\kern0pt}\ \isactrlbold {\isadigit{0}}\isasep\isanewline%
}%
\SNIP{Hybrids-Paper-Statements:thm:zsx-lt0W-2}{%
{\isasymlbrakk}\isavar{{\isasymGamma}}\ {\isasymturnstile}\ \isavar{d}\ \isactrlbold N{\isacharsemicolon}{\kern0pt}\ \isavar{{\isasymGamma}}\ {\isasymturnstile}\ \isavar{c}\ \isactrlbold N{\isacharsemicolon}{\kern0pt}\ \isavar{{\isasymGamma}}\ {\isasymturnstile}\ \isaconst{rga{\isachardot}{\kern0pt}gapSub}\ {\isacharparenleft}{\kern0pt}\isactrlbold S\ \isavar{d}{\isacharparenright}{\kern0pt}\ \isavar{c}\ \isactrlbold {\isacharequal}{\kern0pt}\ \isactrlbold {\isadigit{0}}{\isacharsemicolon}{\kern0pt}\ \isavar{{\isasymGamma}}\ {\isasymturnstile}\ \isaconst{rga{\isachardot}{\kern0pt}gapSub}\ \isavar{c}\ \isactrlbold {\isadigit{0}}\ \isactrlbold {\isacharequal}{\kern0pt}\ \isactrlbold {\isadigit{0}}{\isacharsemicolon}{\kern0pt}\ \isaconst{wft}\ \isavar{d}{\isacharsemicolon}{\kern0pt}\ \isaconst{wft}\ \isavar{c}{\isasymrbrakk}\ {\isasymLongrightarrow}\ \isavar{{\isasymGamma}}\ {\isasymturnstile}\ \isaconst{rga{\isachardot}{\kern0pt}gapSub}\ {\isacharparenleft}{\kern0pt}\isactrlbold S\ \isavar{d}{\isacharparenright}{\kern0pt}\ \isactrlbold {\isadigit{0}}\ \isactrlbold {\isacharequal}{\kern0pt}\ \isactrlbold {\isadigit{0}}}%
}%
\SNIP{Hybrids-Paper-Statements:thm:zsx-lt-predW-0}{%
\isakeywordONE{thm}\isamarkupfalse%
\ zsx{\isacharunderscore}{\kern0pt}lt{\isacharunderscore}{\kern0pt}predW%
\isanewline%
}%
\SNIP{Hybrids-Paper-Statements:thm:zsx-lt-predW-1}{%
\isa{{\isasymlbrakk}\isavar{{\isasymGamma}}\ {\isasymturnstile}\ \isavar{d}\ \isactrlbold N{\isacharsemicolon}{\kern0pt}\ \isavar{{\isasymGamma}}\ {\isasymturnstile}\ \isavar{c}\ \isactrlbold N{\isacharsemicolon}{\kern0pt}\ \isavar{{\isasymGamma}}\ {\isasymturnstile}\ \isavar{n}\ \isactrlbold N{\isacharsemicolon}{\kern0pt}\ \isavar{{\isasymGamma}}\ {\isasymturnstile}\ \isaconst{rga{\isachardot}{\kern0pt}gapSub}\ {\isacharparenleft}{\kern0pt}\isactrlbold S\ \isavar{d}{\isacharparenright}{\kern0pt}\ \isavar{c}\ \isactrlbold {\isacharequal}{\kern0pt}\ \isactrlbold {\isadigit{0}}{\isacharsemicolon}{\kern0pt}\ \isavar{{\isasymGamma}}\ {\isasymturnstile}\ \isaconst{rga{\isachardot}{\kern0pt}gapSub}\ \isavar{c}\ {\isacharparenleft}{\kern0pt}\isactrlbold S\ \isavar{n}{\isacharparenright}{\kern0pt}\ \isactrlbold {\isacharequal}{\kern0pt}\ \isactrlbold {\isadigit{0}}{\isacharsemicolon}{\kern0pt}\ \isaconst{wft}\ \isavar{d}{\isacharsemicolon}{\kern0pt}\ \isaconst{wft}\ \isavar{c}{\isacharsemicolon}{\kern0pt}\ \isaconst{wft}\ \isavar{n}{\isasymrbrakk}\ {\isasymLongrightarrow}\ \isavar{{\isasymGamma}}\ {\isasymturnstile}\ \isaconst{rga{\isachardot}{\kern0pt}gapSub}\ \isavar{d}\ \isavar{n}\ \isactrlbold {\isacharequal}{\kern0pt}\ \isactrlbold {\isadigit{0}}}%
}%
\SNIP{Hybrids-Paper-Statements:thm:zsx-tot-step-0}{%
\isakeywordONE{thm}\isamarkupfalse%
\ zsx{\isacharunderscore}{\kern0pt}tot{\isacharunderscore}{\kern0pt}step%
\isanewline%
}%
\SNIP{Hybrids-Paper-Statements:thm:zsx-tot-step-1}{%
\isa{{\isasymlbrakk}\isaconst{wfcW}\ \isafree{W}\ \isavar{{\isasymGamma}}{\isacharsemicolon}{\kern0pt}\ \isavar{{\isasymGamma}}\ {\isasymturnstile}\ \isavar{c}\ \isactrlbold N{\isacharsemicolon}{\kern0pt}\ \isaconst{wft}\ \isavar{c}{\isacharsemicolon}{\kern0pt}\ \isavar{{\isasymGamma}}\ {\isasymturnstile}\ \isafree{Dm}\ \isavar{e}{\isacharsemicolon}{\kern0pt}\ {\isasymAnd}\isabound{{\isasymDelta}}\ \isabound{d}\ \isabound{e{\isacharprime}{\kern0pt}}{\isachardot}{\kern0pt}\ {\isasymlbrakk}\isaconst{wfcW}\ \isafree{W}\ \isabound{{\isasymDelta}}{\isacharsemicolon}{\kern0pt}\ {\isasymAnd}\isabound{{\isasymphi}}{\isachardot}{\kern0pt}\ \isavar{{\isasymGamma}}\ {\isasymturnstile}\ \isabound{{\isasymphi}}\ {\isasymLongrightarrow}\ \isabound{{\isasymDelta}}\ {\isasymturnstile}\ \isabound{{\isasymphi}}{\isacharsemicolon}{\kern0pt}\ \isaconst{wft}\ \isabound{d}{\isacharsemicolon}{\kern0pt}\ \isabound{{\isasymDelta}}\ {\isasymturnstile}\ \isabound{d}\ \isactrlbold N{\isacharsemicolon}{\kern0pt}\ \isabound{{\isasymDelta}}\ {\isasymturnstile}\ \isaconst{rga{\isachardot}{\kern0pt}gapSub}\ {\isacharparenleft}{\kern0pt}\isactrlbold S\ \isabound{d}{\isacharparenright}{\kern0pt}\ \isavar{c}\ \isactrlbold {\isacharequal}{\kern0pt}\ \isactrlbold {\isadigit{0}}{\isacharsemicolon}{\kern0pt}\ \isabound{{\isasymDelta}}\ {\isasymturnstile}\ \isafree{Dm}\ \isabound{e{\isacharprime}{\kern0pt}}{\isasymrbrakk}\ {\isasymLongrightarrow}\ \isabound{{\isasymDelta}}\ {\isasymturnstile}\ \isaconst{zsx{\isacharunderscore}{\kern0pt}Sat}\ \isabound{d}\ \isabound{e{\isacharprime}{\kern0pt}}\ \isactrlbold B{\isasymrbrakk}\ {\isasymLongrightarrow}\ \isavar{{\isasymGamma}}\ {\isasymturnstile}\ \isaconst{zsx{\isacharunderscore}{\kern0pt}Sat}\ \isavar{c}\ \isavar{e}\ \isactrlbold B}%
}%
\SNIP{Hybrids-Paper-Statements:context:wellorder+1-0}{%
\isakeywordONE{context}\isamarkupfalse%
\ wellorder%
}%
\SNIP{Hybrids-Paper-Statements:thm:LeastI-0}{%
\isakeywordONE{thm}\isamarkupfalse%
\ LeastI%
\isanewline%
}%
\SNIP{Hybrids-Paper-Statements:thm:LeastI-1}{%
\isa{\isavar{P}\ \isavar{k}\ {\isasymLongrightarrow}\ \isavar{P}\ {\isacharparenleft}{\kern0pt}LEAST\ \isabound{x}{\isachardot}{\kern0pt}\ \isavar{P}\ \isabound{x}{\isacharparenright}{\kern0pt}}%
}%
\SNIP{Hybrids-Paper-Statements:context:sig-model-0}{%
\isakeywordONE{context}\isamarkupfalse%
\ sig{\isacharunderscore}{\kern0pt}model%
}%
\SNIP{Hybrids-Paper-Statements:thm:M-upd-0}{%
\isakeywordONE{thm}\isamarkupfalse%
\ M{\isacharunderscore}{\kern0pt}upd%
\isanewline%
}%
\SNIP{Hybrids-Paper-Statements:thm:M-upd-1}{%
\isa{{\isasymlbrakk}\isafree{M}\ \isavar{e}\ \isavar{u}\ \isavar{n}{\isacharsemicolon}{\kern0pt}\ \isafree{M}\ \isavar{e}\ \isavar{u{\isacharprime}{\kern0pt}}\ \isavar{n}{\isacharsemicolon}{\kern0pt}\ \isafree{M}\ \isavar{e}\ {\isacharparenleft}{\kern0pt}\isavar{{\isasymsigma}}{\isacharparenleft}{\kern0pt}\isavar{i}\ {\isacharcolon}{\kern0pt}{\isacharequal}{\kern0pt}\ \isavar{u}{\isacharparenright}{\kern0pt}\ {\isasymdownharpoonleft}\ \isavar{p}{\isacharparenright}{\kern0pt}\ \isavar{r}{\isasymrbrakk}\ {\isasymLongrightarrow}\ \isafree{M}\ \isavar{e}\ {\isacharparenleft}{\kern0pt}\isavar{{\isasymsigma}}{\isacharparenleft}{\kern0pt}\isavar{i}\ {\isacharcolon}{\kern0pt}{\isacharequal}{\kern0pt}\ \isavar{u{\isacharprime}{\kern0pt}}{\isacharparenright}{\kern0pt}\ {\isasymdownharpoonleft}\ \isavar{p}{\isacharparenright}{\kern0pt}\ \isavar{r}}%
}%
\SNIP{Hybrids-Paper-Statements:thm:sm-nat-ind-any-0}{%
\isakeywordONE{thm}\isamarkupfalse%
\ sm{\isacharunderscore}{\kern0pt}nat{\isacharunderscore}{\kern0pt}ind{\isacharunderscore}{\kern0pt}any%
\isanewline%
}%
\SNIP{Hybrids-Paper-Statements:thm:sm-nat-ind-any-1}{%
\isa{{\isasymlbrakk}\isaconst{smjtW}\ \isafree{W}\ \isafree{M}\ \isavar{{\isasymGamma}}\ {\isacharparenleft}{\kern0pt}{\isacharbrackleft}{\kern0pt}\isavar{i}{\isasymZpinj}\isactrlbold {\isadigit{0}}{\isacharbrackright}{\kern0pt}\isavar{c}{\isacharparenright}{\kern0pt}{\isacharsemicolon}{\kern0pt}\ \isaconst{smjtW}\ \isafree{W}\ \isafree{M}\ {\isacharparenleft}{\kern0pt}\isaconst{trmVar}\ \isavar{i}\ \isactrlbold N\ {\isasymtriangleright}\ \isavar{c}\ {\isasymtriangleright}\ \isavar{{\isasymGamma}}{\isacharparenright}{\kern0pt}\ {\isacharparenleft}{\kern0pt}{\isacharbrackleft}{\kern0pt}\isavar{i}{\isasymZpinj}\isactrlbold S\ \isaconst{trmVar}\ \isavar{i}{\isacharbrackright}{\kern0pt}\isavar{c}{\isacharparenright}{\kern0pt}{\isacharsemicolon}{\kern0pt}\ \isaconst{smjtW}\ \isafree{W}\ \isafree{M}\ \isavar{{\isasymGamma}}\ {\isacharparenleft}{\kern0pt}\isavar{a}\ \isactrlbold N{\isacharparenright}{\kern0pt}{\isacharsemicolon}{\kern0pt}\ {\isasymnot}\ \isaconst{free}\ \isavar{i}\ \isavar{{\isasymGamma}}{\isasymrbrakk}\ {\isasymLongrightarrow}\ \isaconst{smjtW}\ \isafree{W}\ \isafree{M}\ \isavar{{\isasymGamma}}\ {\isacharparenleft}{\kern0pt}{\isacharbrackleft}{\kern0pt}\isavar{i}{\isasymZpinj}\isavar{a}{\isacharbrackright}{\kern0pt}\isavar{c}{\isacharparenright}{\kern0pt}}%
}%
\SNIP{Hybrids-Paper-Statements:context:gsem-sound+1-0}{%
\isakeywordONE{context}\isamarkupfalse%
\ gsem{\isacharunderscore}{\kern0pt}sound%
}%
\SNIP{Hybrids-Paper-Statements:thm:S-split-0}{%
\isakeywordONE{thm}\isamarkupfalse%
\ S{\isacharunderscore}{\kern0pt}split%
\isanewline%
}%
\SNIP{Hybrids-Paper-Statements:thm:S-split-1}{%
\isa{\isafree{S}\ \isavar{P}\ \isavar{H}\ \isavar{c}\ {\isasymLongrightarrow}\ \isavar{P}\ {\isasymD}{\isasymlbrakk}\isavar{H}\ {\isasymturnstile}\ \isavar{c}{\isasymrbrakk}\ {\isasymor}\ \isafree{X}\ \isavar{P}\ \isavar{H}\ \isavar{c}}%
}%
\SNIP{Hybrids-Paper-Statements:thm:gs-disj-prop-0}{%
\isakeywordONE{thm}\isamarkupfalse%
\ gs{\isacharunderscore}{\kern0pt}disj{\isacharunderscore}{\kern0pt}prop%
\isanewline%
}%
\SNIP{Hybrids-Paper-Statements:thm:gs-disj-prop-1}{%
\isa{{\isasymemptyset}\ {\isasymturnstile}\ \isavar{a}\ \isactrlbold {\isasymor}\ \isavar{b}\ {\isasymLongrightarrow}\ {\isasymemptyset}\ {\isasymturnstile}\ \isavar{a}\ {\isasymor}\ {\isasymemptyset}\ {\isasymturnstile}\ \isavar{b}}%
}%
\SNIP{Hybrids-Paper-Statements:thm:gs-not-all-witness-0}{%
\isakeywordONE{thm}\isamarkupfalse%
\ gs{\isacharunderscore}{\kern0pt}not{\isacharunderscore}{\kern0pt}all{\isacharunderscore}{\kern0pt}witness%
\isanewline%
}%
\SNIP{Hybrids-Paper-Statements:thm:gs-not-all-witness-1}{%
\isa{{\isasymemptyset}\ {\isasymturnstile}\ \isactrlbold {\isasymnot}\isactrlbold A\ \isactrlbold {\isasymcdot}\ \isavar{u}\ {\isasymLongrightarrow}\ {\isasymexists}\isabound{n}{\isachardot}{\kern0pt}\ {\isasymemptyset}\ {\isasymturnstile}\ \isactrlbold {\isasymnot}\isavar{u}\ \isactrlbold {\isasymcdot}\ {\isacharparenleft}{\kern0pt}\isactrlbold n\isabound{n}{\isacharparenright}{\kern0pt}}%
}%
\SNIP{Hybrids-Paper-Statements:thm:gs-open-iff-0}{%
\isakeywordONE{thm}\isamarkupfalse%
\ gs{\isacharunderscore}{\kern0pt}open{\isacharunderscore}{\kern0pt}iff%
\isanewline%
}%
\SNIP{Hybrids-Paper-Statements:thm:gs-open-iff-1}{%
\isa{\isaconst{wft}\ \isavar{c}\ {\isasymLongrightarrow}\ {\isacharparenleft}{\kern0pt}{\isasymemptyset}\ {\isasymturnstile}\ \isavar{c}{\isacharparenright}{\kern0pt}\ {\isacharequal}{\kern0pt}\ {\isacharparenleft}{\kern0pt}{\isasymexists}\isabound{s}{\isachardot}{\kern0pt}\ \isaconst{gwosr}\ \isabound{s}\ \isavar{c}\ {\isasymlbrace}\isaconst{True}{\isasymrbrace}{\isacharparenright}{\kern0pt}}%
}%
\SNIP{Hybrids-Paper-Statements:thm:gs-provable-gwosr-0}{%
\isakeywordONE{thm}\isamarkupfalse%
\ gs{\isacharunderscore}{\kern0pt}provable{\isacharunderscore}{\kern0pt}gwosr%
\isanewline%
}%
\SNIP{Hybrids-Paper-Statements:thm:gs-provable-gwosr-1}{%
\isa{{\isasymemptyset}\ {\isasymturnstile}\ \isavar{c}\ {\isasymLongrightarrow}\ {\isasymexists}\isabound{s}{\isachardot}{\kern0pt}\ \isaconst{gwosr}\ \isabound{s}\ \isavar{c}\ {\isasymlbrace}\isaconst{True}{\isasymrbrace}}%
}%
\SNIP{Hybrids-Paper-Statements:thm:pg-cert-not-gap-step-0}{%
\isakeywordONE{thm}\isamarkupfalse%
\ pg{\isacharunderscore}{\kern0pt}cert{\isacharunderscore}{\kern0pt}not{\isacharunderscore}{\kern0pt}gap{\isacharunderscore}{\kern0pt}step%
\isanewline%
}%
\SNIP{Hybrids-Paper-Statements:thm:pg-cert-not-gap-step-1}{%
\isa{{\isasymlbrakk}\isaconst{hstep}\ {\isacharparenleft}{\kern0pt}\isavar{f}\ \isactrlbold {\isasymcdot}\ {\isacharparenleft}{\kern0pt}\isactrlbold n\isavar{n}{\isacharparenright}{\kern0pt}{\isacharparenright}{\kern0pt}\ \isavar{{\isasymphi}}{\isacharsemicolon}{\kern0pt}\ \isaconst{wft}\ \isavar{f}{\isacharsemicolon}{\kern0pt}\ {\isasymnot}\ \isaconst{kst{\isacharunderscore}{\kern0pt}decided}\ {\isacharparenleft}{\kern0pt}{\isasymturnstile}{\isacharparenright}{\kern0pt}\ \isavar{{\isasymphi}}{\isasymrbrakk}\ {\isasymLongrightarrow}\ {\isasymnot}\ \isaconst{pg{\isacharunderscore}{\kern0pt}cert}\ {\isacharparenleft}{\kern0pt}{\isasymturnstile}{\isacharparenright}{\kern0pt}\ \isavar{f}}%
}%
\SNIP{Hybrids-Paper-Statements:thm:pg-no-fict-0}{%
\isakeywordONE{thm}\isamarkupfalse%
\ pg{\isacharunderscore}{\kern0pt}no{\isacharunderscore}{\kern0pt}fict%
\isanewline%
}%
\SNIP{Hybrids-Paper-Statements:thm:pg-no-fict-1}{%
\isa{{\isasymnot}\ \isaconst{kst{\isacharunderscore}{\kern0pt}fict}\ {\isacharparenleft}{\kern0pt}{\isasymturnstile}{\isacharparenright}{\kern0pt}\ \isavar{{\isasymphi}}}%
}%
\SNIP{Hybrids-Paper-Statements:thm:pgf2-hcMem-not-cert-0}{%
\isakeywordONE{thm}\isamarkupfalse%
\ pgf{\isadigit{2}}{\isacharunderscore}{\kern0pt}hcMem{\isacharunderscore}{\kern0pt}not{\isacharunderscore}{\kern0pt}cert%
\isanewline%
}%
\SNIP{Hybrids-Paper-Statements:thm:pgf2-hcMem-not-cert-1}{%
\isa{{\isasymnot}\ {\isasymemptyset}\ {\isasymturnstile}\ \isactrlbold A\ \isactrlbold {\isasymcdot}\ \isaconst{ofam}\ \isavar{x}\ \isactrlbold B\ {\isasymLongrightarrow}\ {\isasymnot}\ \isaconst{pg{\isacharunderscore}{\kern0pt}cert}\ {\isacharparenleft}{\kern0pt}{\isasymturnstile}{\isacharparenright}{\kern0pt}\ \isaconst{pgfFam{\isadigit{2}}}}%
}%
\SNIP{Hybrids-Paper-Statements:thm:prf-gowsjt-0}{%
\isakeywordONE{thm}\isamarkupfalse%
\ prf{\isacharunderscore}{\kern0pt}gowsjt%
\isanewline%
}%
\SNIP{Hybrids-Paper-Statements:thm:prf-gowsjt-1}{%
\isa{{\isasymlbrakk}\isaconst{gS{\isachardot}{\kern0pt}valid}\ \isavar{P}{\isacharsemicolon}{\kern0pt}\ \isavar{P}\ {\isasymC}{\isasymlbrakk}\isavar{H}\ {\isasymturnstile}\ \isavar{c}{\isasymrbrakk}{\isacharsemicolon}{\kern0pt}\ \isaconst{wfc}\ \isavar{H}{\isasymrbrakk}\ {\isasymLongrightarrow}\ \isaconst{gowsjt}\ \isavar{H}\ \isavar{c}}%
}%
\SNIP{Hybrids-Paper-Statements:thm:X-sound-0}{%
\isakeywordONE{thm}\isamarkupfalse%
\ X{\isacharunderscore}{\kern0pt}sound%
\isanewline%
}%
\SNIP{Hybrids-Paper-Statements:thm:X-sound-1}{%
\isa{{\isasymlbrakk}\isafree{X}\ \isavar{P}\ \isavar{H}\ \isavar{c}{\isacharsemicolon}{\kern0pt}\ \isaconst{gS{\isachardot}{\kern0pt}valid}\ \isavar{P}{\isacharsemicolon}{\kern0pt}\ {\isasymAnd}\isabound{H{\isacharprime}{\kern0pt}}\ \isabound{c{\isacharprime}{\kern0pt}}{\isachardot}{\kern0pt}\ {\isasymlbrakk}\isavar{P}\ {\isasymC}{\isasymlbrakk}\isabound{H{\isacharprime}{\kern0pt}}\ {\isasymturnstile}\ \isabound{c{\isacharprime}{\kern0pt}}{\isasymrbrakk}{\isacharsemicolon}{\kern0pt}\ \isaconst{wfc}\ \isabound{H{\isacharprime}{\kern0pt}}{\isasymrbrakk}\ {\isasymLongrightarrow}\ \isaconst{gowsjt}\ \isabound{H{\isacharprime}{\kern0pt}}\ \isabound{c{\isacharprime}{\kern0pt}}{\isacharsemicolon}{\kern0pt}\ \isaconst{wfc}\ \isavar{H}{\isasymrbrakk}\ {\isasymLongrightarrow}\ \isaconst{gowsjt}\ \isavar{H}\ \isavar{c}}%
}%
\SNIP{Hybrids-Paper-Statements:context:gset-sigW-0}{%
\isakeywordONE{context}\isamarkupfalse%
\ gset{\isacharunderscore}{\kern0pt}sigW%
}%
\SNIP{Hybrids-Paper-Statements:thm:W-gz-tr-0}{%
\isakeywordONE{thm}\isamarkupfalse%
\ W{\isacharunderscore}{\kern0pt}gz{\isacharunderscore}{\kern0pt}tr%
\isanewline%
}%
\SNIP{Hybrids-Paper-Statements:thm:W-gz-tr-1}{%
\isa{\isafree{W}\ {\isacharparenleft}{\kern0pt}\isaconst{gz{\isacharunderscore}{\kern0pt}tr}\ \isavar{{\isasymphi}}{\isacharparenright}{\kern0pt}}%
}%
\SNIP{Hybrids-Paper-Statements:thm:free-gz-tr-0}{%
\isakeywordONE{thm}\isamarkupfalse%
\ free{\isacharunderscore}{\kern0pt}gz{\isacharunderscore}{\kern0pt}tr%
\isanewline%
}%
\SNIP{Hybrids-Paper-Statements:thm:free-gz-tr-1}{%
\isa{\isaconst{free}\ \isavar{i}\ {\isacharparenleft}{\kern0pt}\isaconst{gz{\isacharunderscore}{\kern0pt}tr}\ \isavar{{\isasymphi}}{\isacharparenright}{\kern0pt}\ {\isasymLongrightarrow}\ \isaconst{free}\ \isavar{i}\ \isavar{{\isasymphi}}}%
}%
\SNIP{Hybrids-Paper-Statements:thm:gzTh-lift0-0}{%
\isakeywordONE{thm}\isamarkupfalse%
\ gzTh{\isacharunderscore}{\kern0pt}lift{\isadigit{0}}%
\isanewline%
}%
\SNIP{Hybrids-Paper-Statements:thm:gzTh-lift0-1}{%
\isa{\isaconst{gzTh}\ {\isacharparenleft}{\kern0pt}{\isadigit{0}}\ {\isasymtriangleright}\ \isaconst{Suc}\ {\isacharbar}{\kern0pt}{\isacharbackquote}{\kern0pt}{\isacharbar}{\kern0pt}\ \isavar{X}{\isacharparenright}{\kern0pt}\ {\isacharequal}{\kern0pt}\ \isafree{sS}\ \isactrlbold v\isactrlsub {\isadigit{0}}\ {\isasymtriangleright}\ {\isasymupharpoonleft}\isaconst{gzTh}\ \isavar{X}}%
}%
\SNIP{Hybrids-Paper-Statements:thm:gzTh-subf-var-0}{%
\isakeywordONE{thm}\isamarkupfalse%
\ gzTh{\isacharunderscore}{\kern0pt}subf{\isacharunderscore}{\kern0pt}var%
\isanewline%
}%
\SNIP{Hybrids-Paper-Statements:thm:gzTh-subf-var-1}{%
\isa{{\isacharparenleft}{\kern0pt}{\isasymAnd}\isabound{i}{\isachardot}{\kern0pt}\ \isavar{{\isasymsigma}}\ \isabound{i}\ {\isacharequal}{\kern0pt}\ \isaconst{trmVar}\ {\isacharparenleft}{\kern0pt}\isavar{g}\ \isabound{i}{\isacharparenright}{\kern0pt}{\isacharparenright}{\kern0pt}\ {\isasymLongrightarrow}\ {\isacharparenleft}{\kern0pt}{\isasymdownharpoonleft}{\isacharparenright}{\kern0pt}\ \isavar{{\isasymsigma}}\ {\isacharbar}{\kern0pt}{\isacharbackquote}{\kern0pt}{\isacharbar}{\kern0pt}\ \isaconst{gzTh}\ \isavar{X}\ {\isacharequal}{\kern0pt}\ \isaconst{gzTh}\ {\isacharparenleft}{\kern0pt}\isavar{g}\ {\isacharbar}{\kern0pt}{\isacharbackquote}{\kern0pt}{\isacharbar}{\kern0pt}\ \isavar{X}{\isacharparenright}{\kern0pt}}%
}%
\SNIP{Hybrids-Paper-Statements:thm:gz-tr-ac-0}{%
\isakeywordONE{thm}\isamarkupfalse%
\ gz{\isacharunderscore}{\kern0pt}tr{\isacharunderscore}{\kern0pt}ac%
\isanewline%
}%
\SNIP{Hybrids-Paper-Statements:thm:gz-tr-ac-1}{%
\isa{\isaconst{gz{\isacharunderscore}{\kern0pt}tr}\ {\isacharparenleft}{\kern0pt}\isaconst{zf{\isacharunderscore}{\kern0pt}syntax{\isachardot}{\kern0pt}zf{\isacharunderscore}{\kern0pt}ac}\ {\isasymlbrace}\isaconst{roNot}{\isasymrbrace}\ {\isasymlbrace}\isaconst{roOr}{\isasymrbrace}\ {\isasymlbrace}\isaconst{roEq}{\isasymrbrace}\ {\isadigit{1}}{\isadigit{0}}\ {\isadigit{1}}{\isadigit{1}}{\isacharparenright}{\kern0pt}\ {\isacharequal}{\kern0pt}\ \isaconst{gz{\isacharunderscore}{\kern0pt}ac{\isacharunderscore}{\kern0pt}tau}}%
}%
\SNIP{Hybrids-Paper-Statements:thm:gz-tr-bsub-var-0}{%
\isakeywordONE{thm}\isamarkupfalse%
\ gz{\isacharunderscore}{\kern0pt}tr{\isacharunderscore}{\kern0pt}bsub{\isacharunderscore}{\kern0pt}var%
\isanewline%
}%
\SNIP{Hybrids-Paper-Statements:thm:gz-tr-bsub-var-1}{%
\isa{\isaconst{zf{\isacharunderscore}{\kern0pt}syntax{\isachardot}{\kern0pt}zz{\isacharunderscore}{\kern0pt}zwf}\ {\isasymlbrace}\isaconst{roNot}{\isasymrbrace}\ {\isasymlbrace}\isaconst{roOr}{\isasymrbrace}\ {\isasymlbrace}\isaconst{roEq}{\isasymrbrace}\ {\isadigit{1}}{\isadigit{0}}\ {\isadigit{1}}{\isadigit{1}}\ \isavar{b}\ {\isasymLongrightarrow}\ \isaconst{gz{\isacharunderscore}{\kern0pt}tr}\ {\isacharparenleft}{\kern0pt}\isaconst{bsub}\ {\isacharparenleft}{\kern0pt}\isaconst{trmVar}\ \isavar{q}{\isacharparenright}{\kern0pt}\ \isavar{b}{\isacharparenright}{\kern0pt}\ {\isacharequal}{\kern0pt}\ \isaconst{bsub}\ {\isacharparenleft}{\kern0pt}\isaconst{trmVar}\ \isavar{q}{\isacharparenright}{\kern0pt}\ {\isacharparenleft}{\kern0pt}\isaconst{gz{\isacharunderscore}{\kern0pt}tr}\ \isavar{b}{\isacharparenright}{\kern0pt}}%
}%
\SNIP{Hybrids-Paper-Statements:thm:gz-tr-ext-0}{%
\isakeywordONE{thm}\isamarkupfalse%
\ gz{\isacharunderscore}{\kern0pt}tr{\isacharunderscore}{\kern0pt}ext%
\isanewline%
}%
\SNIP{Hybrids-Paper-Statements:thm:gz-tr-ext-1}{%
\isa{\isaconst{gz{\isacharunderscore}{\kern0pt}tr}\ {\isacharparenleft}{\kern0pt}\isaconst{zf{\isacharunderscore}{\kern0pt}syntax{\isachardot}{\kern0pt}zf{\isacharunderscore}{\kern0pt}ext}\ {\isasymlbrace}\isaconst{roNot}{\isasymrbrace}\ {\isasymlbrace}\isaconst{roOr}{\isasymrbrace}\ {\isasymlbrace}\isaconst{roEq}{\isasymrbrace}\ {\isadigit{1}}{\isadigit{0}}\ {\isadigit{1}}{\isadigit{1}}{\isacharparenright}{\kern0pt}\ {\isacharequal}{\kern0pt}\ \isafree{sAll}\ {\isacharparenleft}{\kern0pt}\isactrlbold {\isasymlambda}\isafree{sAll}\ {\isacharparenleft}{\kern0pt}\isactrlbold {\isasymlambda}{\isacharparenleft}{\kern0pt}\isafree{sAll}\ {\isacharparenleft}{\kern0pt}\isactrlbold {\isasymlambda}{\isacharparenleft}{\kern0pt}\isafree{sMem}\ \isactrlbold v\isactrlsub {\isadigit{0}}\ {\isacharparenleft}{\kern0pt}\isaconst{trmVar}\ {\isadigit{2}}{\isacharparenright}{\kern0pt}\ \isactrlbold {\isasymlongleftrightarrow}\ \isafree{sMem}\ \isactrlbold v\isactrlsub {\isadigit{0}}\ {\isacharparenleft}{\kern0pt}\isaconst{trmVar}\ {\isadigit{1}}{\isacharparenright}{\kern0pt}{\isacharparenright}{\kern0pt}{\isacharparenright}{\kern0pt}\ \isactrlbold {\isasymlongrightarrow}\ \isafree{sEq}\ {\isacharparenleft}{\kern0pt}\isaconst{trmVar}\ {\isadigit{1}}{\isacharparenright}{\kern0pt}\ \isactrlbold v\isactrlsub {\isadigit{0}}{\isacharparenright}{\kern0pt}{\isacharparenright}{\kern0pt}{\isacharparenright}{\kern0pt}}%
}%
\SNIP{Hybrids-Paper-Statements:thm:gz-tr-lift-0}{%
\isakeywordONE{thm}\isamarkupfalse%
\ gz{\isacharunderscore}{\kern0pt}tr{\isacharunderscore}{\kern0pt}lift%
\isanewline%
}%
\SNIP{Hybrids-Paper-Statements:thm:gz-tr-lift-1}{%
\isa{\isaconst{zf{\isacharunderscore}{\kern0pt}syntax{\isachardot}{\kern0pt}zz{\isacharunderscore}{\kern0pt}zwf}\ {\isasymlbrace}\isaconst{roNot}{\isasymrbrace}\ {\isasymlbrace}\isaconst{roOr}{\isasymrbrace}\ {\isasymlbrace}\isaconst{roEq}{\isasymrbrace}\ {\isadigit{1}}{\isadigit{0}}\ {\isadigit{1}}{\isadigit{1}}\ \isavar{{\isasymphi}}\ {\isasymLongrightarrow}\ \isaconst{gz{\isacharunderscore}{\kern0pt}tr}\ {\isacharparenleft}{\kern0pt}\isaconst{lift}\ \isavar{v}\ \isavar{n}\ \isavar{{\isasymphi}}{\isacharparenright}{\kern0pt}\ {\isacharequal}{\kern0pt}\ \isaconst{lift}\ \isavar{v}\ \isavar{n}\ {\isacharparenleft}{\kern0pt}\isaconst{gz{\isacharunderscore}{\kern0pt}tr}\ \isavar{{\isasymphi}}{\isacharparenright}{\kern0pt}}%
}%
\SNIP{Hybrids-Paper-Statements:thm:gz-tr-lift-fset-0}{%
\isakeywordONE{thm}\isamarkupfalse%
\ gz{\isacharunderscore}{\kern0pt}tr{\isacharunderscore}{\kern0pt}lift{\isacharunderscore}{\kern0pt}fset%
\isanewline%
}%
\SNIP{Hybrids-Paper-Statements:thm:gz-tr-lift-fset-1}{%
\isa{{\isacharparenleft}{\kern0pt}{\isasymAnd}\isabound{{\isasympsi}}{\isachardot}{\kern0pt}\ \isabound{{\isasympsi}}\ {\isacharbar}{\kern0pt}{\isasymin}{\isacharbar}{\kern0pt}\ \isavar{{\isasymGamma}}\ {\isasymLongrightarrow}\ \isaconst{zf{\isacharunderscore}{\kern0pt}syntax{\isachardot}{\kern0pt}zz{\isacharunderscore}{\kern0pt}zwf}\ {\isasymlbrace}\isaconst{roNot}{\isasymrbrace}\ {\isasymlbrace}\isaconst{roOr}{\isasymrbrace}\ {\isasymlbrace}\isaconst{roEq}{\isasymrbrace}\ {\isadigit{1}}{\isadigit{0}}\ {\isadigit{1}}{\isadigit{1}}\ \isabound{{\isasympsi}}{\isacharparenright}{\kern0pt}\ {\isasymLongrightarrow}\ \isaconst{gz{\isacharunderscore}{\kern0pt}tr}\ {\isacharbar}{\kern0pt}{\isacharbackquote}{\kern0pt}{\isacharbar}{\kern0pt}\ \isaconst{lift}\ \isavar{v}\ \isavar{n}\ \isavar{{\isasymGamma}}\ {\isacharequal}{\kern0pt}\ \isaconst{lift}\ \isavar{v}\ \isavar{n}\ {\isacharparenleft}{\kern0pt}\isaconst{gz{\isacharunderscore}{\kern0pt}tr}\ {\isacharbar}{\kern0pt}{\isacharbackquote}{\kern0pt}{\isacharbar}{\kern0pt}\ \isavar{{\isasymGamma}}{\isacharparenright}{\kern0pt}}%
}%
\SNIP{Hybrids-Paper-Statements:thm:gz-tr-rep-0}{%
\isakeywordONE{thm}\isamarkupfalse%
\ gz{\isacharunderscore}{\kern0pt}tr{\isacharunderscore}{\kern0pt}rep%
\isanewline%
}%
\SNIP{Hybrids-Paper-Statements:thm:gz-tr-rep-1}{%
\isa{\isaconst{zf{\isacharunderscore}{\kern0pt}syntax{\isachardot}{\kern0pt}zz{\isacharunderscore}{\kern0pt}zwf}\ {\isasymlbrace}\isaconst{roNot}{\isasymrbrace}\ {\isasymlbrace}\isaconst{roOr}{\isasymrbrace}\ {\isasymlbrace}\isaconst{roEq}{\isasymrbrace}\ {\isadigit{1}}{\isadigit{0}}\ {\isadigit{1}}{\isadigit{1}}\ \isavar{{\isasymphi}}\ {\isasymLongrightarrow}\ \isaconst{gz{\isacharunderscore}{\kern0pt}tr}\ {\isacharparenleft}{\kern0pt}\isaconst{zf{\isacharunderscore}{\kern0pt}syntax{\isachardot}{\kern0pt}zf{\isacharunderscore}{\kern0pt}rep}\ {\isasymlbrace}\isaconst{roNot}{\isasymrbrace}\ {\isasymlbrace}\isaconst{roOr}{\isasymrbrace}\ {\isasymlbrace}\isaconst{roEq}{\isasymrbrace}\ {\isadigit{1}}{\isadigit{0}}\ {\isadigit{1}}{\isadigit{1}}\ \isavar{{\isasymphi}}{\isacharparenright}{\kern0pt}\ {\isacharequal}{\kern0pt}\ \isaconst{gz{\isacharunderscore}{\kern0pt}rep{\isacharunderscore}{\kern0pt}tau}\ {\isacharparenleft}{\kern0pt}\isaconst{gz{\isacharunderscore}{\kern0pt}tr}\ \isavar{{\isasymphi}}{\isacharparenright}{\kern0pt}}%
}%
\SNIP{Hybrids-Paper-Statements:thm:gz-tr-sub1-var-0}{%
\isakeywordONE{thm}\isamarkupfalse%
\ gz{\isacharunderscore}{\kern0pt}tr{\isacharunderscore}{\kern0pt}sub{\isadigit{1}}{\isacharunderscore}{\kern0pt}var%
\isanewline%
}%
\SNIP{Hybrids-Paper-Statements:thm:gz-tr-sub1-var-1}{%
\isa{\isaconst{zf{\isacharunderscore}{\kern0pt}syntax{\isachardot}{\kern0pt}zz{\isacharunderscore}{\kern0pt}zwf}\ {\isasymlbrace}\isaconst{roNot}{\isasymrbrace}\ {\isasymlbrace}\isaconst{roOr}{\isasymrbrace}\ {\isasymlbrace}\isaconst{roEq}{\isasymrbrace}\ {\isadigit{1}}{\isadigit{0}}\ {\isadigit{1}}{\isadigit{1}}\ \isavar{{\isasymphi}}\ {\isasymLongrightarrow}\ \isaconst{gz{\isacharunderscore}{\kern0pt}tr}\ {\isacharparenleft}{\kern0pt}{\isacharbrackleft}{\kern0pt}\isavar{i}{\isasymZpinj}\isaconst{trmVar}\ \isavar{q}{\isacharbrackright}{\kern0pt}\isavar{{\isasymphi}}{\isacharparenright}{\kern0pt}\ {\isacharequal}{\kern0pt}\ {\isacharbrackleft}{\kern0pt}\isavar{i}{\isasymZpinj}\isaconst{trmVar}\ \isavar{q}{\isacharbrackright}{\kern0pt}\isaconst{gz{\isacharunderscore}{\kern0pt}tr}\ \isavar{{\isasymphi}}}%
}%
\SNIP{Hybrids-Paper-Statements:thm:gz-tr-subf-0}{%
\isakeywordONE{thm}\isamarkupfalse%
\ gz{\isacharunderscore}{\kern0pt}tr{\isacharunderscore}{\kern0pt}subf%
\isanewline%
}%
\SNIP{Hybrids-Paper-Statements:thm:gz-tr-subf-1}{%
\isa{{\isasymlbrakk}\isaconst{zf{\isacharunderscore}{\kern0pt}syntax{\isachardot}{\kern0pt}zz{\isacharunderscore}{\kern0pt}zwf}\ {\isasymlbrace}\isaconst{roNot}{\isasymrbrace}\ {\isasymlbrace}\isaconst{roOr}{\isasymrbrace}\ {\isasymlbrace}\isaconst{roEq}{\isasymrbrace}\ {\isadigit{1}}{\isadigit{0}}\ {\isadigit{1}}{\isadigit{1}}\ \isavar{{\isasymphi}}{\isacharsemicolon}{\kern0pt}\ {\isasymAnd}\isabound{i}{\isachardot}{\kern0pt}\ \isaconst{free}\ \isabound{i}\ \isavar{{\isasymphi}}\ {\isasymLongrightarrow}\ {\isasymexists}\isabound{q}{\isachardot}{\kern0pt}\ \isavar{{\isasymsigma}}\ \isabound{i}\ {\isacharequal}{\kern0pt}\ \isaconst{trmVar}\ \isabound{q}{\isasymrbrakk}\ {\isasymLongrightarrow}\ \isaconst{gz{\isacharunderscore}{\kern0pt}tr}\ {\isacharparenleft}{\kern0pt}\isavar{{\isasymsigma}}\ {\isasymdownharpoonleft}\ \isavar{{\isasymphi}}{\isacharparenright}{\kern0pt}\ {\isacharequal}{\kern0pt}\ \isavar{{\isasymsigma}}\ {\isasymdownharpoonleft}\ \isaconst{gz{\isacharunderscore}{\kern0pt}tr}\ \isavar{{\isasymphi}}}%
}%
\SNIP{Hybrids-Paper-Statements:context:omega-model-0}{%
\isakeywordONE{context}\isamarkupfalse%
\ omega{\isacharunderscore}{\kern0pt}model%
}%
\SNIP{Hybrids-Paper-Statements:thm:ati-M-sound-0}{%
\isakeywordONE{thm}\isamarkupfalse%
\ ati{\isacharunderscore}{\kern0pt}M{\isacharunderscore}{\kern0pt}sound%
\isanewline%
}%
\SNIP{Hybrids-Paper-Statements:thm:ati-M-sound-1}{%
\isa{\isafree{M}\ {\isacharparenleft}{\kern0pt}\isactrlbold A\ \isactrlbold {\isasymcdot}\ {\isacharparenleft}{\kern0pt}\isactrlbold {\isasymlambda}{\isacharparenleft}{\kern0pt}{\isacharparenleft}{\kern0pt}{\isasymupharpoonleft}\isavar{u}{\isacharparenright}{\kern0pt}\ \isactrlbold {\isasymcdot}\ \isactrlbold v\isactrlsub {\isadigit{0}}\ \isactrlbold B{\isacharparenright}{\kern0pt}{\isacharparenright}{\kern0pt}{\isacharparenright}{\kern0pt}\ {\isasymlbrace}\isaconst{True}{\isasymrbrace}\ {\isasymLongrightarrow}\ \isafree{M}\ {\isacharparenleft}{\kern0pt}\isactrlbold A\ \isactrlbold {\isasymcdot}\ \isavar{u}\ \isactrlbold B{\isacharparenright}{\kern0pt}\ {\isasymlbrace}\isaconst{True}{\isasymrbrace}}%
}%
\SNIP{Hybrids-Paper-Statements:context:semiring-bits-0}{%
\isakeywordONE{context}\isamarkupfalse%
\ semiring{\isacharunderscore}{\kern0pt}bits%
}%
\SNIP{Hybrids-Paper-Statements:thm:bit-eq-iff-0}{%
\isakeywordONE{thm}\isamarkupfalse%
\ bit{\isacharunderscore}{\kern0pt}eq{\isacharunderscore}{\kern0pt}iff%
\isanewline%
}%
\SNIP{Hybrids-Paper-Statements:thm:bit-eq-iff-1}{%
\isa{{\isacharparenleft}{\kern0pt}\isavar{a}\ {\isacharequal}{\kern0pt}\ \isavar{b}{\isacharparenright}{\kern0pt}\ {\isacharequal}{\kern0pt}\ {\isacharparenleft}{\kern0pt}{\isasymforall}\isabound{n}{\isachardot}{\kern0pt}\ \isaconst{possible{\isacharunderscore}{\kern0pt}bit}\ TYPE{\isacharparenleft}{\kern0pt}\isatfree{{\isacharprime}{\kern0pt}a}{\isacharparenright}{\kern0pt}\ \isabound{n}\ {\isasymlongrightarrow}\ \isaconst{bit}\ \isavar{a}\ \isabound{n}\ {\isacharequal}{\kern0pt}\ \isaconst{bit}\ \isavar{b}\ \isabound{n}{\isacharparenright}{\kern0pt}}%
}%
\SNIP{Hybrids-Paper-Statements:thm:bit-less-0}{%
\isakeywordONE{thm}\isamarkupfalse%
\ bit{\isacharunderscore}{\kern0pt}less%
\isanewline%
}%
\SNIP{Hybrids-Paper-Statements:thm:bit-less-1}{%
\isa{\isaconst{bit}\ \isavar{y}\ \isavar{x}\ {\isasymLongrightarrow}\ \isavar{x}\ {\isacharless}{\kern0pt}\ \isavar{y}}%
}%
\SNIP{Hybrids-Paper-Statements:thm:cz-fires-all-strict-0}{%
\isakeywordONE{thm}\isamarkupfalse%
\ cz{\isacharunderscore}{\kern0pt}fires{\isacharunderscore}{\kern0pt}all{\isacharunderscore}{\kern0pt}strict%
\isanewline%
}%
\SNIP{Hybrids-Paper-Statements:thm:cz-fires-all-strict-1}{%
\isa{\isaconst{cz{\isacharunderscore}{\kern0pt}fires{\isacharunderscore}{\kern0pt}all}\ \isavar{Xs}\ \isavar{Rs}\ {\isasymLongrightarrow}\ \isaconst{cz{\isacharunderscore}{\kern0pt}fires{\isacharunderscore}{\kern0pt}all}\ {\isacharparenleft}{\kern0pt}\isaconst{map}\ \isaconst{rga{\isachardot}{\kern0pt}cz{\isacharunderscore}{\kern0pt}sgIdx}\ \isavar{Xs}{\isacharparenright}{\kern0pt}\ {\isacharparenleft}{\kern0pt}\isaconst{map}\ \isaconst{rga{\isachardot}{\kern0pt}cz{\isacharunderscore}{\kern0pt}grd}\ \isavar{Rs}{\isacharparenright}{\kern0pt}}%
}%
\SNIP{Hybrids-Paper-Statements:thm:cz-tblFinCS-ConE-full-fin-0}{%
\isakeywordONE{thm}\isamarkupfalse%
\ cz{\isacharunderscore}{\kern0pt}tblFinCS{\isacharunderscore}{\kern0pt}ConE{\isacharunderscore}{\kern0pt}full{\isacharunderscore}{\kern0pt}fin%
\isanewline%
}%
\SNIP{Hybrids-Paper-Statements:thm:cz-tblFinCS-ConE-full-fin-1}{%
\isa{\isaconst{gzf{\isacharunderscore}{\kern0pt}full{\isacharunderscore}{\kern0pt}fin{\isacharunderscore}{\kern0pt}ent}\ {\isasymemptyset}\ {\isacharparenleft}{\kern0pt}\isaconst{rga{\isachardot}{\kern0pt}ConOf}\ {\isacharparenleft}{\kern0pt}\isaconst{rga{\isachardot}{\kern0pt}iChkD}\ {\isacharparenleft}{\kern0pt}\isaconst{rga{\isachardot}{\kern0pt}drvChkIdxG}\ \isaconst{rga{\isachardot}{\kern0pt}cz{\isacharunderscore}{\kern0pt}tblFinCS}{\isacharparenright}{\kern0pt}{\isacharparenright}{\kern0pt}\ \isaconst{rga{\isachardot}{\kern0pt}cz{\isacharunderscore}{\kern0pt}badE}{\isacharparenright}{\kern0pt}}%
}%
\SNIP{Hybrids-Paper-Statements:thm:fresh-tower-0}{%
\isakeywordONE{thm}\isamarkupfalse%
\ fresh{\isacharunderscore}{\kern0pt}tower%
\isanewline%
}%
\SNIP{Hybrids-Paper-Statements:thm:fresh-tower-1}{%
\isa{{\isacharparenleft}{\kern0pt}{\isasymAnd}\isabound{v}{\isachardot}{\kern0pt}\ {\isasymlbrakk}{\isasymAnd}\isabound{k}\ \isabound{t}{\isachardot}{\kern0pt}\ {\isasymlbrakk}\isabound{v}\ {\isasymle}\ \isabound{k}{\isacharsemicolon}{\kern0pt}\ \isabound{t}\ {\isasymin}\ \isaconst{set}\ \isavar{ts}{\isasymrbrakk}\ {\isasymLongrightarrow}\ \isaconst{fresh}\ \isabound{k}\ \isabound{t}{\isacharsemicolon}{\kern0pt}\ {\isasymAnd}\isabound{k}\ \isabound{t}{\isachardot}{\kern0pt}\ {\isasymlbrakk}\isabound{v}\ {\isasymle}\ \isabound{k}{\isacharsemicolon}{\kern0pt}\ \isabound{t}\ {\isasymin}\ \isaconst{set}\ \isavar{ts}{\isasymrbrakk}\ {\isasymLongrightarrow}\ {\isasymnot}\ \isaconst{free}\ \isabound{k}\ \isabound{t}{\isacharsemicolon}{\kern0pt}\ {\isasymAnd}\isabound{k}{\isachardot}{\kern0pt}\ \isabound{v}\ {\isasymle}\ \isabound{k}\ {\isasymLongrightarrow}\ \isaconst{fresh}\ \isabound{k}\ \isavar{{\isasymGamma}}{\isacharsemicolon}{\kern0pt}\ {\isasymAnd}\isabound{k}{\isachardot}{\kern0pt}\ \isabound{v}\ {\isasymle}\ \isabound{k}\ {\isasymLongrightarrow}\ {\isasymnot}\ \isaconst{free}\ \isabound{k}\ \isavar{{\isasymGamma}}{\isasymrbrakk}\ {\isasymLongrightarrow}\ \isavar{thesis}{\isacharparenright}{\kern0pt}\ {\isasymLongrightarrow}\ \isavar{thesis}}%
}%
\SNIP{Hybrids-Paper-Statements:thm:gi-entails-re-0}{%
\isakeywordONE{thm}\isamarkupfalse%
\ gi{\isacharunderscore}{\kern0pt}entails{\isacharunderscore}{\kern0pt}re%
\isanewline%
}%
\SNIP{Hybrids-Paper-Statements:thm:gi-entails-re-1}{%
\isa{\isaconst{renp}\ {\isacharparenleft}{\kern0pt}{\isasymlambda}\isabound{z}{\isachardot}{\kern0pt}\ \isaconst{prf{\isacharunderscore}{\kern0pt}derives{\isachardot}{\kern0pt}entails}\ \isaconst{gi{\isachardot}{\kern0pt}derives}\ {\isacharparenleft}{\kern0pt}\isaconst{decode}\ {\isacharparenleft}{\kern0pt}\isaconst{cpx}\ \isabound{z}{\isacharparenright}{\kern0pt}{\isacharparenright}{\kern0pt}\ {\isacharparenleft}{\kern0pt}\isaconst{decode}\ {\isacharparenleft}{\kern0pt}\isaconst{cpy}\ \isabound{z}{\isacharparenright}{\kern0pt}{\isacharparenright}{\kern0pt}{\isacharparenright}{\kern0pt}}%
}%
\SNIP{Hybrids-Paper-Statements:thm:gi-gcalc-0}{%
\isakeywordONE{thm}\isamarkupfalse%
\ gi{\isacharunderscore}{\kern0pt}gcalc%
\isanewline%
}%
\SNIP{Hybrids-Paper-Statements:thm:gi-gcalc-1}{%
\isa{\isaconst{gcalc}\ {\isacharparenleft}{\kern0pt}\isaconst{prf{\isacharunderscore}{\kern0pt}derives{\isachardot}{\kern0pt}entails}\ \isaconst{gi{\isachardot}{\kern0pt}derives}{\isacharparenright}{\kern0pt}}%
}%
\SNIP{Hybrids-Paper-Statements:thm:gmk-pos-er-0}{%
\isakeywordONE{thm}\isamarkupfalse%
\ gmk{\isacharunderscore}{\kern0pt}pos{\isacharunderscore}{\kern0pt}er%
\isanewline%
}%
\SNIP{Hybrids-Paper-Statements:thm:gmk-pos-er-1}{%
\isa{\isaconst{gmk{\isacharunderscore}{\kern0pt}pos}\ {\isacharparenleft}{\kern0pt}\isaconst{gms{\isacharunderscore}{\kern0pt}erT}\ \isavar{A}{\isacharparenright}{\kern0pt}\ {\isacharequal}{\kern0pt}\ \isaconst{gml{\isacharunderscore}{\kern0pt}pos}\ \isavar{A}}%
}%
\SNIP{Hybrids-Paper-Statements:thm:gmk-pos-sub-0}{%
\isakeywordONE{thm}\isamarkupfalse%
\ gmk{\isacharunderscore}{\kern0pt}pos{\isacharunderscore}{\kern0pt}sub%
\isanewline%
}%
\SNIP{Hybrids-Paper-Statements:thm:gmk-pos-sub-1}{%
\isa{\isaconst{gmk{\isacharunderscore}{\kern0pt}pos}\ {\isacharparenleft}{\kern0pt}\isaconst{gms{\isacharunderscore}{\kern0pt}subT}\ \isavar{{\isasymsigma}}\ \isavar{A}{\isacharparenright}{\kern0pt}\ {\isacharequal}{\kern0pt}\ \isaconst{gmk{\isacharunderscore}{\kern0pt}pos}\ \isavar{A}}%
}%
\SNIP{Hybrids-Paper-Statements:thm:gmk-ty-induct-0}{%
\isakeywordONE{thm}\isamarkupfalse%
\ gmk{\isacharunderscore}{\kern0pt}ty{\isacharunderscore}{\kern0pt}induct%
\isanewline%
}%
\SNIP{Hybrids-Paper-Statements:thm:gmk-ty-induct-1}{%
\isa{{\isasymlbrakk}{\isasymAnd}\isabound{A}\ \isabound{B}{\isachardot}{\kern0pt}\ {\isasymlbrakk}\isavar{P}\ \isabound{A}{\isacharsemicolon}{\kern0pt}\ \isavar{P}\ \isabound{B}{\isasymrbrakk}\ {\isasymLongrightarrow}\ \isavar{P}\ {\isacharparenleft}{\kern0pt}\isaconst{gmsPi}\ \isabound{A}\ \isabound{B}{\isacharparenright}{\kern0pt}{\isacharsemicolon}{\kern0pt}\ {\isasymAnd}\isabound{A}\ \isabound{B}{\isachardot}{\kern0pt}\ {\isasymlbrakk}\isavar{P}\ \isabound{A}{\isacharsemicolon}{\kern0pt}\ \isavar{P}\ \isabound{B}{\isasymrbrakk}\ {\isasymLongrightarrow}\ \isavar{P}\ {\isacharparenleft}{\kern0pt}\isaconst{gmsSig}\ \isabound{A}\ \isabound{B}{\isacharparenright}{\kern0pt}{\isacharsemicolon}{\kern0pt}\ {\isasymAnd}\isabound{A}\ \isabound{B}{\isachardot}{\kern0pt}\ {\isasymlbrakk}\isavar{P}\ \isabound{A}{\isacharsemicolon}{\kern0pt}\ \isavar{P}\ \isabound{B}{\isasymrbrakk}\ {\isasymLongrightarrow}\ \isavar{P}\ {\isacharparenleft}{\kern0pt}\isaconst{gmsPlus}\ \isabound{A}\ \isabound{B}{\isacharparenright}{\kern0pt}{\isacharsemicolon}{\kern0pt}\ {\isasymAnd}\isabound{A}\ \isabound{a}\ \isabound{b}{\isachardot}{\kern0pt}\ \isavar{P}\ \isabound{A}\ {\isasymLongrightarrow}\ \isavar{P}\ {\isacharparenleft}{\kern0pt}\isaconst{gmsId}\ \isabound{A}\ \isabound{a}\ \isabound{b}{\isacharparenright}{\kern0pt}{\isacharsemicolon}{\kern0pt}\ {\isasymAnd}\isabound{n}{\isachardot}{\kern0pt}\ \isavar{P}\ {\isacharparenleft}{\kern0pt}\isaconst{gmsFin}\ \isabound{n}{\isacharparenright}{\kern0pt}{\isacharsemicolon}{\kern0pt}\ \isavar{P}\ \isaconst{gmsNat}{\isacharsemicolon}{\kern0pt}\ \isavar{P}\ \isaconst{gmsU}{\isacharsemicolon}{\kern0pt}\ {\isasymAnd}\isabound{a}{\isachardot}{\kern0pt}\ \isavar{P}\ {\isacharparenleft}{\kern0pt}\isaconst{gmsT}\ \isabound{a}{\isacharparenright}{\kern0pt}{\isasymrbrakk}\ {\isasymLongrightarrow}\ \isavar{P}\ \isavar{X}}%
}%
\SNIP{Hybrids-Paper-Statements:thm:gmk-vctxGF-mono-0}{%
\isakeywordONE{thm}\isamarkupfalse%
\ gmk{\isacharunderscore}{\kern0pt}vctxGF{\isacharunderscore}{\kern0pt}mono%
\isanewline%
}%
\SNIP{Hybrids-Paper-Statements:thm:gmk-vctxGF-mono-1}{%
\isa{{\isasymlbrakk}{\isasymAnd}\isabound{A}{\isachardot}{\kern0pt}\ \isavar{g}\ \isabound{A}\ {\isasymLongrightarrow}\ \isavar{g{\isacharprime}{\kern0pt}}\ \isabound{A}{\isacharsemicolon}{\kern0pt}\ \isaconst{gmk{\isacharunderscore}{\kern0pt}vctxGF}\ \isavar{g}\ \isavar{n}\ \isavar{{\isasymGamma}}{\isasymrbrakk}\ {\isasymLongrightarrow}\ \isaconst{gmk{\isacharunderscore}{\kern0pt}vctxGF}\ \isavar{g{\isacharprime}{\kern0pt}}\ \isavar{n}\ \isavar{{\isasymGamma}}}%
}%
\SNIP{Hybrids-Paper-Statements:thm:gml-derGF-mono-0}{%
\isakeywordONE{thm}\isamarkupfalse%
\ gml{\isacharunderscore}{\kern0pt}derGF{\isacharunderscore}{\kern0pt}mono%
\isanewline%
}%
\SNIP{Hybrids-Paper-Statements:thm:gml-derGF-mono-1}{%
\isa{{\isasymlbrakk}{\isasymAnd}\isabound{A}{\isachardot}{\kern0pt}\ \isavar{g}\ \isabound{A}\ {\isasymLongrightarrow}\ \isavar{g{\isacharprime}{\kern0pt}}\ \isabound{A}{\isacharsemicolon}{\kern0pt}\ \isaconst{gml{\isacharunderscore}{\kern0pt}derGF}\ \isavar{g}\ \isavar{n}\ \isavar{J}{\isasymrbrakk}\ {\isasymLongrightarrow}\ \isaconst{gml{\isacharunderscore}{\kern0pt}derGF}\ \isavar{g{\isacharprime}{\kern0pt}}\ \isavar{n}\ \isavar{J}}%
}%
\SNIP{Hybrids-Paper-Statements:thm:gml-derP-der-0}{%
\isakeywordONE{thm}\isamarkupfalse%
\ gml{\isacharunderscore}{\kern0pt}derP{\isacharunderscore}{\kern0pt}der%
\isanewline%
}%
\SNIP{Hybrids-Paper-Statements:thm:gml-derP-der-1}{%
\isa{\isaconst{gml{\isacharunderscore}{\kern0pt}derP}\ \isavar{J}\ {\isasymLongrightarrow}\ \isaconst{gml{\isacharunderscore}{\kern0pt}der}\ \isavar{J}}%
}%
\SNIP{Hybrids-Paper-Statements:thm:gml-der-ElEq-El-0}{%
\isakeywordONE{thm}\isamarkupfalse%
\ gml{\isacharunderscore}{\kern0pt}der{\isacharunderscore}{\kern0pt}ElEq{\isacharunderscore}{\kern0pt}El%
\isanewline%
}%
\SNIP{Hybrids-Paper-Statements:thm:gml-der-ElEq-El-1}{%
\isa{\isaconst{gml{\isacharunderscore}{\kern0pt}derF}\ \isavar{n}\ {\isacharparenleft}{\kern0pt}\isaconst{JElEq}\ \isavar{{\isasymGamma}}\ \isavar{a}\ \isavar{b}\ \isavar{A}{\isacharparenright}{\kern0pt}\ {\isasymLongrightarrow}\ \isaconst{gml{\isacharunderscore}{\kern0pt}derF}\ \isavar{n}\ {\isacharparenleft}{\kern0pt}\isaconst{JEl}\ \isavar{{\isasymGamma}}\ \isavar{a}\ \isavar{A}{\isacharparenright}{\kern0pt}}%
}%
\SNIP{Hybrids-Paper-Statements:thm:gml-der-ElEq-El2-0}{%
\isakeywordONE{thm}\isamarkupfalse%
\ gml{\isacharunderscore}{\kern0pt}der{\isacharunderscore}{\kern0pt}ElEq{\isacharunderscore}{\kern0pt}El{\isadigit{2}}%
\isanewline%
}%
\SNIP{Hybrids-Paper-Statements:thm:gml-der-ElEq-El2-1}{%
\isa{\isaconst{gml{\isacharunderscore}{\kern0pt}derF}\ \isavar{n}\ {\isacharparenleft}{\kern0pt}\isaconst{JElEq}\ \isavar{{\isasymGamma}}\ \isavar{a}\ \isavar{b}\ \isavar{A}{\isacharparenright}{\kern0pt}\ {\isasymLongrightarrow}\ \isaconst{gml{\isacharunderscore}{\kern0pt}derF}\ \isavar{n}\ {\isacharparenleft}{\kern0pt}\isaconst{JEl}\ \isavar{{\isasymGamma}}\ \isavar{b}\ \isavar{A}{\isacharparenright}{\kern0pt}}%
}%
\SNIP{Hybrids-Paper-Statements:thm:gml-der-ElEq-Ty-0}{%
\isakeywordONE{thm}\isamarkupfalse%
\ gml{\isacharunderscore}{\kern0pt}der{\isacharunderscore}{\kern0pt}ElEq{\isacharunderscore}{\kern0pt}Ty%
\isanewline%
}%
\SNIP{Hybrids-Paper-Statements:thm:gml-der-ElEq-Ty-1}{%
\isa{\isaconst{gml{\isacharunderscore}{\kern0pt}derF}\ \isavar{n}\ {\isacharparenleft}{\kern0pt}\isaconst{JElEq}\ \isavar{{\isasymGamma}}\ \isavar{a}\ \isavar{b}\ \isavar{A}{\isacharparenright}{\kern0pt}\ {\isasymLongrightarrow}\ \isaconst{gml{\isacharunderscore}{\kern0pt}derF}\ \isavar{n}\ {\isacharparenleft}{\kern0pt}\isaconst{JTy}\ \isavar{{\isasymGamma}}\ \isavar{A}{\isacharparenright}{\kern0pt}}%
}%
\SNIP{Hybrids-Paper-Statements:thm:gml-der-El-Ty-0}{%
\isakeywordONE{thm}\isamarkupfalse%
\ gml{\isacharunderscore}{\kern0pt}der{\isacharunderscore}{\kern0pt}El{\isacharunderscore}{\kern0pt}Ty%
\isanewline%
}%
\SNIP{Hybrids-Paper-Statements:thm:gml-der-El-Ty-1}{%
\isa{\isaconst{gml{\isacharunderscore}{\kern0pt}derF}\ \isavar{n}\ {\isacharparenleft}{\kern0pt}\isaconst{JEl}\ \isavar{{\isasymGamma}}\ \isavar{a}\ \isavar{A}{\isacharparenright}{\kern0pt}\ {\isasymLongrightarrow}\ \isaconst{gml{\isacharunderscore}{\kern0pt}derF}\ \isavar{n}\ {\isacharparenleft}{\kern0pt}\isaconst{JTy}\ \isavar{{\isasymGamma}}\ \isavar{A}{\isacharparenright}{\kern0pt}}%
}%
\SNIP{Hybrids-Paper-Statements:thm:gml-der-TyEq-Ty1-0}{%
\isakeywordONE{thm}\isamarkupfalse%
\ gml{\isacharunderscore}{\kern0pt}der{\isacharunderscore}{\kern0pt}TyEq{\isacharunderscore}{\kern0pt}Ty{\isadigit{1}}%
\isanewline%
}%
\SNIP{Hybrids-Paper-Statements:thm:gml-der-TyEq-Ty1-1}{%
\isa{\isaconst{gml{\isacharunderscore}{\kern0pt}derF}\ \isavar{n}\ {\isacharparenleft}{\kern0pt}\isaconst{JTyEq}\ \isavar{{\isasymGamma}}\ \isavar{A}\ \isavar{B}{\isacharparenright}{\kern0pt}\ {\isasymLongrightarrow}\ \isaconst{gml{\isacharunderscore}{\kern0pt}derF}\ \isavar{n}\ {\isacharparenleft}{\kern0pt}\isaconst{JTy}\ \isavar{{\isasymGamma}}\ \isavar{A}{\isacharparenright}{\kern0pt}}%
}%
\SNIP{Hybrids-Paper-Statements:thm:gml-der-TyEq-Ty2-0}{%
\isakeywordONE{thm}\isamarkupfalse%
\ gml{\isacharunderscore}{\kern0pt}der{\isacharunderscore}{\kern0pt}TyEq{\isacharunderscore}{\kern0pt}Ty{\isadigit{2}}%
\isanewline%
}%
\SNIP{Hybrids-Paper-Statements:thm:gml-der-TyEq-Ty2-1}{%
\isa{\isaconst{gml{\isacharunderscore}{\kern0pt}derF}\ \isavar{n}\ {\isacharparenleft}{\kern0pt}\isaconst{JTyEq}\ \isavar{{\isasymGamma}}\ \isavar{A}\ \isavar{B}{\isacharparenright}{\kern0pt}\ {\isasymLongrightarrow}\ \isaconst{gml{\isacharunderscore}{\kern0pt}derF}\ \isavar{n}\ {\isacharparenleft}{\kern0pt}\isaconst{JTy}\ \isavar{{\isasymGamma}}\ \isavar{B}{\isacharparenright}{\kern0pt}}%
}%
\SNIP{Hybrids-Paper-Statements:thm:gml-der-ccEl-0}{%
\isakeywordONE{thm}\isamarkupfalse%
\ gml{\isacharunderscore}{\kern0pt}der{\isacharunderscore}{\kern0pt}ccEl%
\isanewline%
}%
\SNIP{Hybrids-Paper-Statements:thm:gml-der-ccEl-1}{%
\isa{{\isasymlbrakk}\isaconst{gml{\isacharunderscore}{\kern0pt}derF}\ \isavar{n}\ {\isacharparenleft}{\kern0pt}\isaconst{JTyEq}\ \isavar{{\isasymGamma}}\ \isavar{A}\ \isavar{A{\isacharprime}{\kern0pt}}{\isacharparenright}{\kern0pt}{\isacharsemicolon}{\kern0pt}\ \isaconst{gml{\isacharunderscore}{\kern0pt}derF}\ \isavar{n}\ {\isacharparenleft}{\kern0pt}\isaconst{JTy}\ \isavar{{\isasymGamma}}\ \isavar{A{\isacharprime}{\kern0pt}}{\isacharparenright}{\kern0pt}{\isacharsemicolon}{\kern0pt}\ \isaconst{gml{\isacharunderscore}{\kern0pt}derF}\ \isavar{n}\ {\isacharparenleft}{\kern0pt}\isaconst{JEl}\ {\isacharparenleft}{\kern0pt}\isavar{A}\ {\isacharhash}{\kern0pt}\ \isavar{{\isasymGamma}}{\isacharparenright}{\kern0pt}\ \isavar{b}\ \isavar{B}{\isacharparenright}{\kern0pt}{\isasymrbrakk}\ {\isasymLongrightarrow}\ \isaconst{gml{\isacharunderscore}{\kern0pt}derF}\ \isavar{n}\ {\isacharparenleft}{\kern0pt}\isaconst{JEl}\ {\isacharparenleft}{\kern0pt}\isavar{A{\isacharprime}{\kern0pt}}\ {\isacharhash}{\kern0pt}\ \isavar{{\isasymGamma}}{\isacharparenright}{\kern0pt}\ \isavar{b}\ \isavar{B}{\isacharparenright}{\kern0pt}}%
}%
\SNIP{Hybrids-Paper-Statements:thm:gml-der-ccTy-0}{%
\isakeywordONE{thm}\isamarkupfalse%
\ gml{\isacharunderscore}{\kern0pt}der{\isacharunderscore}{\kern0pt}ccTy%
\isanewline%
}%
\SNIP{Hybrids-Paper-Statements:thm:gml-der-ccTy-1}{%
\isa{{\isasymlbrakk}\isaconst{gml{\isacharunderscore}{\kern0pt}derF}\ \isavar{n}\ {\isacharparenleft}{\kern0pt}\isaconst{JTyEq}\ \isavar{{\isasymGamma}}\ \isavar{A}\ \isavar{A{\isacharprime}{\kern0pt}}{\isacharparenright}{\kern0pt}{\isacharsemicolon}{\kern0pt}\ \isaconst{gml{\isacharunderscore}{\kern0pt}derF}\ \isavar{n}\ {\isacharparenleft}{\kern0pt}\isaconst{JTy}\ \isavar{{\isasymGamma}}\ \isavar{A{\isacharprime}{\kern0pt}}{\isacharparenright}{\kern0pt}{\isacharsemicolon}{\kern0pt}\ \isaconst{gml{\isacharunderscore}{\kern0pt}derF}\ \isavar{n}\ {\isacharparenleft}{\kern0pt}\isaconst{JTy}\ {\isacharparenleft}{\kern0pt}\isavar{A}\ {\isacharhash}{\kern0pt}\ \isavar{{\isasymGamma}}{\isacharparenright}{\kern0pt}\ \isavar{B}{\isacharparenright}{\kern0pt}{\isasymrbrakk}\ {\isasymLongrightarrow}\ \isaconst{gml{\isacharunderscore}{\kern0pt}derF}\ \isavar{n}\ {\isacharparenleft}{\kern0pt}\isaconst{JTy}\ {\isacharparenleft}{\kern0pt}\isavar{A{\isacharprime}{\kern0pt}}\ {\isacharhash}{\kern0pt}\ \isavar{{\isasymGamma}}{\isacharparenright}{\kern0pt}\ \isavar{B}{\isacharparenright}{\kern0pt}}%
}%
\SNIP{Hybrids-Paper-Statements:thm:gml-der-cc-mor-0}{%
\isakeywordONE{thm}\isamarkupfalse%
\ gml{\isacharunderscore}{\kern0pt}der{\isacharunderscore}{\kern0pt}cc{\isacharunderscore}{\kern0pt}mor%
\isanewline%
}%
\SNIP{Hybrids-Paper-Statements:thm:gml-der-cc-mor-1}{%
\isa{{\isasymlbrakk}\isaconst{gml{\isacharunderscore}{\kern0pt}derF}\ \isavar{n}\ {\isacharparenleft}{\kern0pt}\isaconst{JTyEq}\ \isavar{{\isasymGamma}}\ \isavar{A}\ \isavar{A{\isacharprime}{\kern0pt}}{\isacharparenright}{\kern0pt}{\isacharsemicolon}{\kern0pt}\ \isaconst{gml{\isacharunderscore}{\kern0pt}derF}\ \isavar{n}\ {\isacharparenleft}{\kern0pt}\isaconst{JTy}\ \isavar{{\isasymGamma}}\ \isavar{A{\isacharprime}{\kern0pt}}{\isacharparenright}{\kern0pt}{\isasymrbrakk}\ {\isasymLongrightarrow}\ \isaconst{gml{\isacharunderscore}{\kern0pt}derF}\ \isavar{n}\ {\isacharparenleft}{\kern0pt}\isaconst{JMor}\ {\isacharparenleft}{\kern0pt}\isavar{A{\isacharprime}{\kern0pt}}\ {\isacharhash}{\kern0pt}\ \isavar{{\isasymGamma}}{\isacharparenright}{\kern0pt}\ \isaconst{gmlV}\ {\isacharparenleft}{\kern0pt}\isavar{A}\ {\isacharhash}{\kern0pt}\ \isavar{{\isasymGamma}}{\isacharparenright}{\kern0pt}{\isacharparenright}{\kern0pt}}%
}%
\SNIP{Hybrids-Paper-Statements:thm:gml-der-eqMor-conv-0}{%
\isakeywordONE{thm}\isamarkupfalse%
\ gml{\isacharunderscore}{\kern0pt}der{\isacharunderscore}{\kern0pt}eqMor{\isacharunderscore}{\kern0pt}conv%
\isanewline%
}%
\SNIP{Hybrids-Paper-Statements:thm:gml-der-eqMor-conv-1}{%
\isa{{\isasymlbrakk}\isaconst{gml{\isacharunderscore}{\kern0pt}derF}\ \isavar{n}\ {\isacharparenleft}{\kern0pt}\isaconst{JMor}\ \isavar{{\isasymDelta}}\ {\isacharparenleft}{\kern0pt}{\isasymlambda}\isabound{i}{\isachardot}{\kern0pt}\ \isavar{{\isasymsigma}}\ {\isacharparenleft}{\kern0pt}\isavar{k}\ {\isacharplus}{\kern0pt}\ \isabound{i}{\isacharparenright}{\kern0pt}{\isacharparenright}{\kern0pt}\ {\isacharparenleft}{\kern0pt}\isaconst{drop}\ \isavar{k}\ \isavar{{\isasymGamma}}{\isacharparenright}{\kern0pt}{\isacharparenright}{\kern0pt}{\isacharsemicolon}{\kern0pt}\ \isavar{k}\ {\isasymle}\ \isaconst{length}\ \isavar{{\isasymGamma}}{\isacharsemicolon}{\kern0pt}\ {\isasymAnd}\isabound{i}{\isachardot}{\kern0pt}\ \isaconst{Suc}\ \isabound{i}\ {\isacharless}{\kern0pt}\ \isavar{k}\ {\isasymLongrightarrow}\ \isaconst{gml{\isacharunderscore}{\kern0pt}derF}\ \isavar{n}\ {\isacharparenleft}{\kern0pt}\isaconst{JTy}\ {\isacharparenleft}{\kern0pt}\isaconst{drop}\ {\isacharparenleft}{\kern0pt}\isaconst{Suc}\ \isabound{i}{\isacharparenright}{\kern0pt}\ \isavar{{\isasymGamma}}{\isacharparenright}{\kern0pt}\ {\isacharparenleft}{\kern0pt}\isavar{{\isasymGamma}}\ {\isacharbang}{\kern0pt}\ \isabound{i}{\isacharparenright}{\kern0pt}{\isacharparenright}{\kern0pt}{\isacharsemicolon}{\kern0pt}\ {\isasymAnd}\isabound{i}{\isachardot}{\kern0pt}\ \isabound{i}\ {\isacharless}{\kern0pt}\ \isavar{k}\ {\isasymLongrightarrow}\ \isaconst{gml{\isacharunderscore}{\kern0pt}derF}\ \isavar{n}\ {\isacharparenleft}{\kern0pt}\isaconst{JElEq}\ \isavar{{\isasymDelta}}\ {\isacharparenleft}{\kern0pt}\isavar{{\isasymsigma}}\ \isabound{i}{\isacharparenright}{\kern0pt}\ {\isacharparenleft}{\kern0pt}\isavar{{\isasymsigma}{\isacharprime}{\kern0pt}}\ \isabound{i}{\isacharparenright}{\kern0pt}\ {\isacharparenleft}{\kern0pt}\isaconst{gml{\isacharunderscore}{\kern0pt}subT}\ {\isacharparenleft}{\kern0pt}{\isasymlambda}\isabound{j}{\isachardot}{\kern0pt}\ \isavar{{\isasymsigma}}\ {\isacharparenleft}{\kern0pt}\isaconst{Suc}\ {\isacharparenleft}{\kern0pt}\isabound{i}\ {\isacharplus}{\kern0pt}\ \isabound{j}{\isacharparenright}{\kern0pt}{\isacharparenright}{\kern0pt}{\isacharparenright}{\kern0pt}\ {\isacharparenleft}{\kern0pt}\isavar{{\isasymGamma}}\ {\isacharbang}{\kern0pt}\ \isabound{i}{\isacharparenright}{\kern0pt}{\isacharparenright}{\kern0pt}{\isacharparenright}{\kern0pt}{\isacharsemicolon}{\kern0pt}\ {\isasymAnd}\isabound{i}{\isachardot}{\kern0pt}\ \isavar{k}\ {\isasymle}\ \isabound{i}\ {\isasymLongrightarrow}\ \isavar{{\isasymsigma}{\isacharprime}{\kern0pt}}\ \isabound{i}\ {\isacharequal}{\kern0pt}\ \isavar{{\isasymsigma}}\ \isabound{i}{\isacharsemicolon}{\kern0pt}\ \isaconst{Suc}\ \isavar{i}\ {\isacharless}{\kern0pt}\ \isavar{k}{\isasymrbrakk}\ {\isasymLongrightarrow}\ \isaconst{gml{\isacharunderscore}{\kern0pt}derF}\ \isavar{n}\ {\isacharparenleft}{\kern0pt}\isaconst{JTyEq}\ \isavar{{\isasymDelta}}\ {\isacharparenleft}{\kern0pt}\isaconst{gml{\isacharunderscore}{\kern0pt}subT}\ {\isacharparenleft}{\kern0pt}{\isasymlambda}\isabound{j}{\isachardot}{\kern0pt}\ \isavar{{\isasymsigma}}\ {\isacharparenleft}{\kern0pt}\isaconst{Suc}\ {\isacharparenleft}{\kern0pt}\isavar{i}\ {\isacharplus}{\kern0pt}\ \isabound{j}{\isacharparenright}{\kern0pt}{\isacharparenright}{\kern0pt}{\isacharparenright}{\kern0pt}\ {\isacharparenleft}{\kern0pt}\isavar{{\isasymGamma}}\ {\isacharbang}{\kern0pt}\ \isavar{i}{\isacharparenright}{\kern0pt}{\isacharparenright}{\kern0pt}\ {\isacharparenleft}{\kern0pt}\isaconst{gml{\isacharunderscore}{\kern0pt}subT}\ {\isacharparenleft}{\kern0pt}{\isasymlambda}\isabound{j}{\isachardot}{\kern0pt}\ \isavar{{\isasymsigma}{\isacharprime}{\kern0pt}}\ {\isacharparenleft}{\kern0pt}\isaconst{Suc}\ {\isacharparenleft}{\kern0pt}\isavar{i}\ {\isacharplus}{\kern0pt}\ \isabound{j}{\isacharparenright}{\kern0pt}{\isacharparenright}{\kern0pt}{\isacharparenright}{\kern0pt}\ {\isacharparenleft}{\kern0pt}\isavar{{\isasymGamma}}\ {\isacharbang}{\kern0pt}\ \isavar{i}{\isacharparenright}{\kern0pt}{\isacharparenright}{\kern0pt}{\isacharparenright}{\kern0pt}}%
}%
\SNIP{Hybrids-Paper-Statements:thm:gml-der-eqMor-morL-0}{%
\isakeywordONE{thm}\isamarkupfalse%
\ gml{\isacharunderscore}{\kern0pt}der{\isacharunderscore}{\kern0pt}eqMor{\isacharunderscore}{\kern0pt}morL%
\isanewline%
}%
\SNIP{Hybrids-Paper-Statements:thm:gml-der-eqMor-morL-1}{%
\isa{{\isasymlbrakk}\isaconst{gml{\isacharunderscore}{\kern0pt}derF}\ \isavar{n}\ {\isacharparenleft}{\kern0pt}\isaconst{JMor}\ \isavar{{\isasymDelta}}\ {\isacharparenleft}{\kern0pt}{\isasymlambda}\isabound{i}{\isachardot}{\kern0pt}\ \isavar{{\isasymsigma}}\ {\isacharparenleft}{\kern0pt}\isavar{k}\ {\isacharplus}{\kern0pt}\ \isabound{i}{\isacharparenright}{\kern0pt}{\isacharparenright}{\kern0pt}\ {\isacharparenleft}{\kern0pt}\isaconst{drop}\ \isavar{k}\ \isavar{{\isasymGamma}}{\isacharparenright}{\kern0pt}{\isacharparenright}{\kern0pt}{\isacharsemicolon}{\kern0pt}\ \isavar{k}\ {\isasymle}\ \isaconst{length}\ \isavar{{\isasymGamma}}{\isacharsemicolon}{\kern0pt}\ {\isasymAnd}\isabound{i}{\isachardot}{\kern0pt}\ \isabound{i}\ {\isacharless}{\kern0pt}\ \isavar{k}\ {\isasymLongrightarrow}\ \isaconst{gml{\isacharunderscore}{\kern0pt}derF}\ \isavar{n}\ {\isacharparenleft}{\kern0pt}\isaconst{JEl}\ \isavar{{\isasymDelta}}\ {\isacharparenleft}{\kern0pt}\isavar{{\isasymsigma}}\ \isabound{i}{\isacharparenright}{\kern0pt}\ {\isacharparenleft}{\kern0pt}\isaconst{gml{\isacharunderscore}{\kern0pt}subT}\ {\isacharparenleft}{\kern0pt}{\isasymlambda}\isabound{j}{\isachardot}{\kern0pt}\ \isavar{{\isasymsigma}}\ {\isacharparenleft}{\kern0pt}\isaconst{Suc}\ {\isacharparenleft}{\kern0pt}\isabound{i}\ {\isacharplus}{\kern0pt}\ \isabound{j}{\isacharparenright}{\kern0pt}{\isacharparenright}{\kern0pt}{\isacharparenright}{\kern0pt}\ {\isacharparenleft}{\kern0pt}\isavar{{\isasymGamma}}\ {\isacharbang}{\kern0pt}\ \isabound{i}{\isacharparenright}{\kern0pt}{\isacharparenright}{\kern0pt}{\isacharparenright}{\kern0pt}{\isasymrbrakk}\ {\isasymLongrightarrow}\ \isaconst{gml{\isacharunderscore}{\kern0pt}derF}\ \isavar{n}\ {\isacharparenleft}{\kern0pt}\isaconst{JMor}\ \isavar{{\isasymDelta}}\ \isavar{{\isasymsigma}}\ \isavar{{\isasymGamma}}{\isacharparenright}{\kern0pt}}%
}%
\SNIP{Hybrids-Paper-Statements:thm:gml-der-eqMor-morR-0}{%
\isakeywordONE{thm}\isamarkupfalse%
\ gml{\isacharunderscore}{\kern0pt}der{\isacharunderscore}{\kern0pt}eqMor{\isacharunderscore}{\kern0pt}morR%
\isanewline%
}%
\SNIP{Hybrids-Paper-Statements:thm:gml-der-eqMor-morR-1}{%
\isa{{\isasymlbrakk}\isaconst{gml{\isacharunderscore}{\kern0pt}derF}\ \isavar{n}\ {\isacharparenleft}{\kern0pt}\isaconst{JMor}\ \isavar{{\isasymDelta}}\ {\isacharparenleft}{\kern0pt}{\isasymlambda}\isabound{i}{\isachardot}{\kern0pt}\ \isavar{{\isasymsigma}}\ {\isacharparenleft}{\kern0pt}\isavar{k}\ {\isacharplus}{\kern0pt}\ \isabound{i}{\isacharparenright}{\kern0pt}{\isacharparenright}{\kern0pt}\ {\isacharparenleft}{\kern0pt}\isaconst{drop}\ \isavar{k}\ \isavar{{\isasymGamma}}{\isacharparenright}{\kern0pt}{\isacharparenright}{\kern0pt}{\isacharsemicolon}{\kern0pt}\ \isavar{k}\ {\isasymle}\ \isaconst{length}\ \isavar{{\isasymGamma}}{\isacharsemicolon}{\kern0pt}\ {\isasymAnd}\isabound{i}{\isachardot}{\kern0pt}\ \isaconst{Suc}\ \isabound{i}\ {\isacharless}{\kern0pt}\ \isavar{k}\ {\isasymLongrightarrow}\ \isaconst{gml{\isacharunderscore}{\kern0pt}derF}\ \isavar{n}\ {\isacharparenleft}{\kern0pt}\isaconst{JTy}\ {\isacharparenleft}{\kern0pt}\isaconst{drop}\ {\isacharparenleft}{\kern0pt}\isaconst{Suc}\ \isabound{i}{\isacharparenright}{\kern0pt}\ \isavar{{\isasymGamma}}{\isacharparenright}{\kern0pt}\ {\isacharparenleft}{\kern0pt}\isavar{{\isasymGamma}}\ {\isacharbang}{\kern0pt}\ \isabound{i}{\isacharparenright}{\kern0pt}{\isacharparenright}{\kern0pt}{\isacharsemicolon}{\kern0pt}\ {\isasymAnd}\isabound{i}{\isachardot}{\kern0pt}\ \isabound{i}\ {\isacharless}{\kern0pt}\ \isavar{k}\ {\isasymLongrightarrow}\ \isaconst{gml{\isacharunderscore}{\kern0pt}derF}\ \isavar{n}\ {\isacharparenleft}{\kern0pt}\isaconst{JElEq}\ \isavar{{\isasymDelta}}\ {\isacharparenleft}{\kern0pt}\isavar{{\isasymsigma}}\ \isabound{i}{\isacharparenright}{\kern0pt}\ {\isacharparenleft}{\kern0pt}\isavar{{\isasymsigma}{\isacharprime}{\kern0pt}}\ \isabound{i}{\isacharparenright}{\kern0pt}\ {\isacharparenleft}{\kern0pt}\isaconst{gml{\isacharunderscore}{\kern0pt}subT}\ {\isacharparenleft}{\kern0pt}{\isasymlambda}\isabound{j}{\isachardot}{\kern0pt}\ \isavar{{\isasymsigma}}\ {\isacharparenleft}{\kern0pt}\isaconst{Suc}\ {\isacharparenleft}{\kern0pt}\isabound{i}\ {\isacharplus}{\kern0pt}\ \isabound{j}{\isacharparenright}{\kern0pt}{\isacharparenright}{\kern0pt}{\isacharparenright}{\kern0pt}\ {\isacharparenleft}{\kern0pt}\isavar{{\isasymGamma}}\ {\isacharbang}{\kern0pt}\ \isabound{i}{\isacharparenright}{\kern0pt}{\isacharparenright}{\kern0pt}{\isacharparenright}{\kern0pt}{\isacharsemicolon}{\kern0pt}\ {\isasymAnd}\isabound{i}{\isachardot}{\kern0pt}\ \isavar{k}\ {\isasymle}\ \isabound{i}\ {\isasymLongrightarrow}\ \isavar{{\isasymsigma}{\isacharprime}{\kern0pt}}\ \isabound{i}\ {\isacharequal}{\kern0pt}\ \isavar{{\isasymsigma}}\ \isabound{i}{\isacharsemicolon}{\kern0pt}\ {\isasymAnd}\isabound{i}{\isachardot}{\kern0pt}\ \isabound{i}\ {\isacharless}{\kern0pt}\ \isavar{k}\ {\isasymLongrightarrow}\ \isaconst{gml{\isacharunderscore}{\kern0pt}derF}\ \isavar{n}\ {\isacharparenleft}{\kern0pt}\isaconst{JEl}\ \isavar{{\isasymDelta}}\ {\isacharparenleft}{\kern0pt}\isavar{{\isasymsigma}{\isacharprime}{\kern0pt}}\ \isabound{i}{\isacharparenright}{\kern0pt}\ {\isacharparenleft}{\kern0pt}\isaconst{gml{\isacharunderscore}{\kern0pt}subT}\ {\isacharparenleft}{\kern0pt}{\isasymlambda}\isabound{j}{\isachardot}{\kern0pt}\ \isavar{{\isasymsigma}}\ {\isacharparenleft}{\kern0pt}\isaconst{Suc}\ {\isacharparenleft}{\kern0pt}\isabound{i}\ {\isacharplus}{\kern0pt}\ \isabound{j}{\isacharparenright}{\kern0pt}{\isacharparenright}{\kern0pt}{\isacharparenright}{\kern0pt}\ {\isacharparenleft}{\kern0pt}\isavar{{\isasymGamma}}\ {\isacharbang}{\kern0pt}\ \isabound{i}{\isacharparenright}{\kern0pt}{\isacharparenright}{\kern0pt}{\isacharparenright}{\kern0pt}{\isasymrbrakk}\ {\isasymLongrightarrow}\ \isaconst{gml{\isacharunderscore}{\kern0pt}derF}\ \isavar{n}\ {\isacharparenleft}{\kern0pt}\isaconst{JMor}\ \isavar{{\isasymDelta}}\ \isavar{{\isasymsigma}{\isacharprime}{\kern0pt}}\ \isavar{{\isasymGamma}}{\isacharparenright}{\kern0pt}}%
}%
\SNIP{Hybrids-Paper-Statements:thm:gml-der-eqSubEl-0}{%
\isakeywordONE{thm}\isamarkupfalse%
\ gml{\isacharunderscore}{\kern0pt}der{\isacharunderscore}{\kern0pt}eqSubEl%
\isanewline%
}%
\SNIP{Hybrids-Paper-Statements:thm:gml-der-eqSubEl-1}{%
\isa{{\isasymlbrakk}\isaconst{gml{\isacharunderscore}{\kern0pt}derF}\ \isavar{n}\ {\isacharparenleft}{\kern0pt}\isaconst{JElEq}\ \isavar{{\isasymGamma}}\ \isavar{a}\ \isavar{a{\isacharprime}{\kern0pt}}\ \isavar{A}{\isacharparenright}{\kern0pt}{\isacharsemicolon}{\kern0pt}\ \isaconst{gml{\isacharunderscore}{\kern0pt}derF}\ \isavar{n}\ {\isacharparenleft}{\kern0pt}\isaconst{JEl}\ {\isacharparenleft}{\kern0pt}\isavar{A}\ {\isacharhash}{\kern0pt}\ \isavar{{\isasymGamma}}{\isacharparenright}{\kern0pt}\ \isavar{b}\ \isavar{B}{\isacharparenright}{\kern0pt}{\isasymrbrakk}\ {\isasymLongrightarrow}\ \isaconst{gml{\isacharunderscore}{\kern0pt}derF}\ \isavar{n}\ {\isacharparenleft}{\kern0pt}\isaconst{JElEq}\ \isavar{{\isasymGamma}}\ {\isacharparenleft}{\kern0pt}\isaconst{gml{\isacharunderscore}{\kern0pt}instO}\ \isavar{a}\ \isavar{b}{\isacharparenright}{\kern0pt}\ {\isacharparenleft}{\kern0pt}\isaconst{gml{\isacharunderscore}{\kern0pt}instO}\ \isavar{a{\isacharprime}{\kern0pt}}\ \isavar{b}{\isacharparenright}{\kern0pt}\ {\isacharparenleft}{\kern0pt}\isaconst{gml{\isacharunderscore}{\kern0pt}instT}\ \isavar{a}\ \isavar{B}{\isacharparenright}{\kern0pt}{\isacharparenright}{\kern0pt}}%
}%
\SNIP{Hybrids-Paper-Statements:thm:gml-der-instEl-0}{%
\isakeywordONE{thm}\isamarkupfalse%
\ gml{\isacharunderscore}{\kern0pt}der{\isacharunderscore}{\kern0pt}instEl%
\isanewline%
}%
\SNIP{Hybrids-Paper-Statements:thm:gml-der-instEl-1}{%
\isa{{\isasymlbrakk}\isaconst{gml{\isacharunderscore}{\kern0pt}derF}\ \isavar{n}\ {\isacharparenleft}{\kern0pt}\isaconst{JEl}\ \isavar{{\isasymGamma}}\ \isavar{a}\ \isavar{A}{\isacharparenright}{\kern0pt}{\isacharsemicolon}{\kern0pt}\ \isaconst{gml{\isacharunderscore}{\kern0pt}derF}\ \isavar{n}\ {\isacharparenleft}{\kern0pt}\isaconst{JEl}\ {\isacharparenleft}{\kern0pt}\isavar{A}\ {\isacharhash}{\kern0pt}\ \isavar{{\isasymGamma}}{\isacharparenright}{\kern0pt}\ \isavar{b}\ \isavar{B}{\isacharparenright}{\kern0pt}{\isasymrbrakk}\ {\isasymLongrightarrow}\ \isaconst{gml{\isacharunderscore}{\kern0pt}derF}\ \isavar{n}\ {\isacharparenleft}{\kern0pt}\isaconst{JEl}\ \isavar{{\isasymGamma}}\ {\isacharparenleft}{\kern0pt}\isaconst{gml{\isacharunderscore}{\kern0pt}instO}\ \isavar{a}\ \isavar{b}{\isacharparenright}{\kern0pt}\ {\isacharparenleft}{\kern0pt}\isaconst{gml{\isacharunderscore}{\kern0pt}instT}\ \isavar{a}\ \isavar{B}{\isacharparenright}{\kern0pt}{\isacharparenright}{\kern0pt}}%
}%
\SNIP{Hybrids-Paper-Statements:thm:gml-der-instTy-0}{%
\isakeywordONE{thm}\isamarkupfalse%
\ gml{\isacharunderscore}{\kern0pt}der{\isacharunderscore}{\kern0pt}instTy%
\isanewline%
}%
\SNIP{Hybrids-Paper-Statements:thm:gml-der-instTy-1}{%
\isa{{\isasymlbrakk}\isaconst{gml{\isacharunderscore}{\kern0pt}derF}\ \isavar{n}\ {\isacharparenleft}{\kern0pt}\isaconst{JEl}\ \isavar{{\isasymGamma}}\ \isavar{a}\ \isavar{A}{\isacharparenright}{\kern0pt}{\isacharsemicolon}{\kern0pt}\ \isaconst{gml{\isacharunderscore}{\kern0pt}derF}\ \isavar{n}\ {\isacharparenleft}{\kern0pt}\isaconst{JTy}\ {\isacharparenleft}{\kern0pt}\isavar{A}\ {\isacharhash}{\kern0pt}\ \isavar{{\isasymGamma}}{\isacharparenright}{\kern0pt}\ \isavar{B}{\isacharparenright}{\kern0pt}{\isasymrbrakk}\ {\isasymLongrightarrow}\ \isaconst{gml{\isacharunderscore}{\kern0pt}derF}\ \isavar{n}\ {\isacharparenleft}{\kern0pt}\isaconst{JTy}\ \isavar{{\isasymGamma}}\ {\isacharparenleft}{\kern0pt}\isaconst{gml{\isacharunderscore}{\kern0pt}instT}\ \isavar{a}\ \isavar{B}{\isacharparenright}{\kern0pt}{\isacharparenright}{\kern0pt}}%
}%
\SNIP{Hybrids-Paper-Statements:thm:gml-der-instTyEq-0}{%
\isakeywordONE{thm}\isamarkupfalse%
\ gml{\isacharunderscore}{\kern0pt}der{\isacharunderscore}{\kern0pt}instTyEq%
\isanewline%
}%
\SNIP{Hybrids-Paper-Statements:thm:gml-der-instTyEq-1}{%
\isa{{\isasymlbrakk}\isaconst{gml{\isacharunderscore}{\kern0pt}derF}\ \isavar{n}\ {\isacharparenleft}{\kern0pt}\isaconst{JEl}\ \isavar{{\isasymGamma}}\ \isavar{a}\ \isavar{A}{\isacharparenright}{\kern0pt}{\isacharsemicolon}{\kern0pt}\ \isaconst{gml{\isacharunderscore}{\kern0pt}derF}\ \isavar{n}\ {\isacharparenleft}{\kern0pt}\isaconst{JTyEq}\ {\isacharparenleft}{\kern0pt}\isavar{A}\ {\isacharhash}{\kern0pt}\ \isavar{{\isasymGamma}}{\isacharparenright}{\kern0pt}\ \isavar{B}\ \isavar{B{\isacharprime}{\kern0pt}}{\isacharparenright}{\kern0pt}{\isasymrbrakk}\ {\isasymLongrightarrow}\ \isaconst{gml{\isacharunderscore}{\kern0pt}derF}\ \isavar{n}\ {\isacharparenleft}{\kern0pt}\isaconst{JTyEq}\ \isavar{{\isasymGamma}}\ {\isacharparenleft}{\kern0pt}\isaconst{gml{\isacharunderscore}{\kern0pt}instT}\ \isavar{a}\ \isavar{B}{\isacharparenright}{\kern0pt}\ {\isacharparenleft}{\kern0pt}\isaconst{gml{\isacharunderscore}{\kern0pt}instT}\ \isavar{a}\ \isavar{B{\isacharprime}{\kern0pt}}{\isacharparenright}{\kern0pt}{\isacharparenright}{\kern0pt}}%
}%
\SNIP{Hybrids-Paper-Statements:thm:gml-der-inst-conv-0}{%
\isakeywordONE{thm}\isamarkupfalse%
\ gml{\isacharunderscore}{\kern0pt}der{\isacharunderscore}{\kern0pt}inst{\isacharunderscore}{\kern0pt}conv%
\isanewline%
}%
\SNIP{Hybrids-Paper-Statements:thm:gml-der-inst-conv-1}{%
\isa{{\isasymlbrakk}\isaconst{gml{\isacharunderscore}{\kern0pt}derF}\ \isavar{n}\ {\isacharparenleft}{\kern0pt}\isaconst{JElEq}\ \isavar{{\isasymGamma}}\ \isavar{c}\ \isavar{c{\isacharprime}{\kern0pt}}\ \isavar{X}{\isacharparenright}{\kern0pt}{\isacharsemicolon}{\kern0pt}\ \isaconst{gml{\isacharunderscore}{\kern0pt}derF}\ \isavar{n}\ {\isacharparenleft}{\kern0pt}\isaconst{JTyEq}\ {\isacharparenleft}{\kern0pt}\isavar{X}\ {\isacharhash}{\kern0pt}\ \isavar{{\isasymGamma}}{\isacharparenright}{\kern0pt}\ \isavar{C}\ \isavar{C{\isacharprime}{\kern0pt}}{\isacharparenright}{\kern0pt}{\isacharsemicolon}{\kern0pt}\ \isaconst{gml{\isacharunderscore}{\kern0pt}derF}\ \isavar{n}\ {\isacharparenleft}{\kern0pt}\isaconst{JEl}\ \isavar{{\isasymGamma}}\ \isavar{c{\isacharprime}{\kern0pt}}\ \isavar{X}{\isacharparenright}{\kern0pt}{\isacharsemicolon}{\kern0pt}\ \isaconst{gml{\isacharunderscore}{\kern0pt}derF}\ \isavar{n}\ {\isacharparenleft}{\kern0pt}\isaconst{JTy}\ {\isacharparenleft}{\kern0pt}\isavar{X}\ {\isacharhash}{\kern0pt}\ \isavar{{\isasymGamma}}{\isacharparenright}{\kern0pt}\ \isavar{C}{\isacharparenright}{\kern0pt}{\isasymrbrakk}\ {\isasymLongrightarrow}\ \isaconst{gml{\isacharunderscore}{\kern0pt}derF}\ \isavar{n}\ {\isacharparenleft}{\kern0pt}\isaconst{JTyEq}\ \isavar{{\isasymGamma}}\ {\isacharparenleft}{\kern0pt}\isaconst{gml{\isacharunderscore}{\kern0pt}instT}\ \isavar{c{\isacharprime}{\kern0pt}}\ \isavar{C{\isacharprime}{\kern0pt}}{\isacharparenright}{\kern0pt}\ {\isacharparenleft}{\kern0pt}\isaconst{gml{\isacharunderscore}{\kern0pt}instT}\ \isavar{c}\ \isavar{C}{\isacharparenright}{\kern0pt}{\isacharparenright}{\kern0pt}}%
}%
\SNIP{Hybrids-Paper-Statements:thm:gml-der-morLift-0}{%
\isakeywordONE{thm}\isamarkupfalse%
\ gml{\isacharunderscore}{\kern0pt}der{\isacharunderscore}{\kern0pt}morLift%
\isanewline%
}%
\SNIP{Hybrids-Paper-Statements:thm:gml-der-morLift-1}{%
\isa{{\isasymlbrakk}\isaconst{gml{\isacharunderscore}{\kern0pt}derF}\ \isavar{n}\ {\isacharparenleft}{\kern0pt}\isaconst{JMor}\ \isavar{{\isasymDelta}}\ \isavar{{\isasymsigma}}\ \isavar{{\isasymGamma}}{\isacharparenright}{\kern0pt}{\isacharsemicolon}{\kern0pt}\ \isaconst{gml{\isacharunderscore}{\kern0pt}derF}\ \isavar{n}\ {\isacharparenleft}{\kern0pt}\isaconst{JTy}\ \isavar{{\isasymGamma}}\ \isavar{A}{\isacharparenright}{\kern0pt}{\isasymrbrakk}\ {\isasymLongrightarrow}\ \isaconst{gml{\isacharunderscore}{\kern0pt}derF}\ \isavar{n}\ {\isacharparenleft}{\kern0pt}\isaconst{JMor}\ {\isacharparenleft}{\kern0pt}\isaconst{gml{\isacharunderscore}{\kern0pt}subT}\ \isavar{{\isasymsigma}}\ \isavar{A}\ {\isacharhash}{\kern0pt}\ \isavar{{\isasymDelta}}{\isacharparenright}{\kern0pt}\ {\isacharparenleft}{\kern0pt}\isaconst{gml{\isacharunderscore}{\kern0pt}upS}\ \isavar{{\isasymsigma}}{\isacharparenright}{\kern0pt}\ {\isacharparenleft}{\kern0pt}\isavar{A}\ {\isacharhash}{\kern0pt}\ \isavar{{\isasymGamma}}{\isacharparenright}{\kern0pt}{\isacharparenright}{\kern0pt}}%
}%
\SNIP{Hybrids-Paper-Statements:thm:gml-der-mor-inst-0}{%
\isakeywordONE{thm}\isamarkupfalse%
\ gml{\isacharunderscore}{\kern0pt}der{\isacharunderscore}{\kern0pt}mor{\isacharunderscore}{\kern0pt}inst%
\isanewline%
}%
\SNIP{Hybrids-Paper-Statements:thm:gml-der-mor-inst-1}{%
\isa{\isaconst{gml{\isacharunderscore}{\kern0pt}derF}\ \isavar{n}\ {\isacharparenleft}{\kern0pt}\isaconst{JEl}\ \isavar{{\isasymGamma}}\ \isavar{a}\ \isavar{A}{\isacharparenright}{\kern0pt}\ {\isasymLongrightarrow}\ \isaconst{gml{\isacharunderscore}{\kern0pt}derF}\ \isavar{n}\ {\isacharparenleft}{\kern0pt}\isaconst{JMor}\ \isavar{{\isasymGamma}}\ {\isacharparenleft}{\kern0pt}\isaconst{case{\isacharunderscore}{\kern0pt}nat}\ \isavar{a}\ \isaconst{gmlV}{\isacharparenright}{\kern0pt}\ {\isacharparenleft}{\kern0pt}\isavar{A}\ {\isacharhash}{\kern0pt}\ \isavar{{\isasymGamma}}{\isacharparenright}{\kern0pt}{\isacharparenright}{\kern0pt}}%
}%
\SNIP{Hybrids-Paper-Statements:thm:gml-der-mor-inst2-0}{%
\isakeywordONE{thm}\isamarkupfalse%
\ gml{\isacharunderscore}{\kern0pt}der{\isacharunderscore}{\kern0pt}mor{\isacharunderscore}{\kern0pt}inst{\isadigit{2}}%
\isanewline%
}%
\SNIP{Hybrids-Paper-Statements:thm:gml-der-mor-inst2-1}{%
\isa{{\isasymlbrakk}\isaconst{gml{\isacharunderscore}{\kern0pt}derF}\ \isavar{n}\ {\isacharparenleft}{\kern0pt}\isaconst{JEl}\ \isavar{{\isasymGamma}}\ \isavar{a}\ \isavar{A}{\isacharparenright}{\kern0pt}{\isacharsemicolon}{\kern0pt}\ \isaconst{gml{\isacharunderscore}{\kern0pt}derF}\ \isavar{n}\ {\isacharparenleft}{\kern0pt}\isaconst{JEl}\ \isavar{{\isasymGamma}}\ \isavar{b}\ {\isacharparenleft}{\kern0pt}\isaconst{gml{\isacharunderscore}{\kern0pt}instT}\ \isavar{a}\ \isavar{B}{\isacharparenright}{\kern0pt}{\isacharparenright}{\kern0pt}{\isasymrbrakk}\ {\isasymLongrightarrow}\ \isaconst{gml{\isacharunderscore}{\kern0pt}derF}\ \isavar{n}\ {\isacharparenleft}{\kern0pt}\isaconst{JMor}\ \isavar{{\isasymGamma}}\ {\isacharparenleft}{\kern0pt}\isaconst{case{\isacharunderscore}{\kern0pt}nat}\ \isavar{b}\ {\isacharparenleft}{\kern0pt}\isaconst{case{\isacharunderscore}{\kern0pt}nat}\ \isavar{a}\ \isaconst{gmlV}{\isacharparenright}{\kern0pt}{\isacharparenright}{\kern0pt}\ {\isacharparenleft}{\kern0pt}\isavar{B}\ {\isacharhash}{\kern0pt}\ \isavar{A}\ {\isacharhash}{\kern0pt}\ \isavar{{\isasymGamma}}{\isacharparenright}{\kern0pt}{\isacharparenright}{\kern0pt}}%
}%
\SNIP{Hybrids-Paper-Statements:thm:gml-der-mor-mInl-0}{%
\isakeywordONE{thm}\isamarkupfalse%
\ gml{\isacharunderscore}{\kern0pt}der{\isacharunderscore}{\kern0pt}mor{\isacharunderscore}{\kern0pt}mInl%
\isanewline%
}%
\SNIP{Hybrids-Paper-Statements:thm:gml-der-mor-mInl-1}{%
\isa{{\isasymlbrakk}\isaconst{gml{\isacharunderscore}{\kern0pt}derF}\ \isavar{n}\ {\isacharparenleft}{\kern0pt}\isaconst{JTy}\ \isavar{{\isasymGamma}}\ \isavar{A}{\isacharparenright}{\kern0pt}{\isacharsemicolon}{\kern0pt}\ \isaconst{gml{\isacharunderscore}{\kern0pt}derF}\ \isavar{n}\ {\isacharparenleft}{\kern0pt}\isaconst{JTy}\ \isavar{{\isasymGamma}}\ \isavar{B}{\isacharparenright}{\kern0pt}{\isasymrbrakk}\ {\isasymLongrightarrow}\ \isaconst{gml{\isacharunderscore}{\kern0pt}derF}\ \isavar{n}\ {\isacharparenleft}{\kern0pt}\isaconst{JMor}\ {\isacharparenleft}{\kern0pt}\isavar{A}\ {\isacharhash}{\kern0pt}\ \isavar{{\isasymGamma}}{\isacharparenright}{\kern0pt}\ {\isacharparenleft}{\kern0pt}\isaconst{case{\isacharunderscore}{\kern0pt}nat}\ {\isacharparenleft}{\kern0pt}\isaconst{gmlInl}\ {\isacharparenleft}{\kern0pt}\isaconst{gmlV}\ {\isadigit{0}}{\isacharparenright}{\kern0pt}{\isacharparenright}{\kern0pt}\ \isaconst{gml{\isacharunderscore}{\kern0pt}wk}{\isacharparenright}{\kern0pt}\ {\isacharparenleft}{\kern0pt}\isaconst{gmlPlus}\ \isavar{A}\ \isavar{B}\ {\isacharhash}{\kern0pt}\ \isavar{{\isasymGamma}}{\isacharparenright}{\kern0pt}{\isacharparenright}{\kern0pt}}%
}%
\SNIP{Hybrids-Paper-Statements:thm:gml-der-mor-mInr-0}{%
\isakeywordONE{thm}\isamarkupfalse%
\ gml{\isacharunderscore}{\kern0pt}der{\isacharunderscore}{\kern0pt}mor{\isacharunderscore}{\kern0pt}mInr%
\isanewline%
}%
\SNIP{Hybrids-Paper-Statements:thm:gml-der-mor-mInr-1}{%
\isa{{\isasymlbrakk}\isaconst{gml{\isacharunderscore}{\kern0pt}derF}\ \isavar{n}\ {\isacharparenleft}{\kern0pt}\isaconst{JTy}\ \isavar{{\isasymGamma}}\ \isavar{A}{\isacharparenright}{\kern0pt}{\isacharsemicolon}{\kern0pt}\ \isaconst{gml{\isacharunderscore}{\kern0pt}derF}\ \isavar{n}\ {\isacharparenleft}{\kern0pt}\isaconst{JTy}\ \isavar{{\isasymGamma}}\ \isavar{B}{\isacharparenright}{\kern0pt}{\isasymrbrakk}\ {\isasymLongrightarrow}\ \isaconst{gml{\isacharunderscore}{\kern0pt}derF}\ \isavar{n}\ {\isacharparenleft}{\kern0pt}\isaconst{JMor}\ {\isacharparenleft}{\kern0pt}\isavar{B}\ {\isacharhash}{\kern0pt}\ \isavar{{\isasymGamma}}{\isacharparenright}{\kern0pt}\ {\isacharparenleft}{\kern0pt}\isaconst{case{\isacharunderscore}{\kern0pt}nat}\ {\isacharparenleft}{\kern0pt}\isaconst{gmlInr}\ {\isacharparenleft}{\kern0pt}\isaconst{gmlV}\ {\isadigit{0}}{\isacharparenright}{\kern0pt}{\isacharparenright}{\kern0pt}\ \isaconst{gml{\isacharunderscore}{\kern0pt}wk}{\isacharparenright}{\kern0pt}\ {\isacharparenleft}{\kern0pt}\isaconst{gmlPlus}\ \isavar{A}\ \isavar{B}\ {\isacharhash}{\kern0pt}\ \isavar{{\isasymGamma}}{\isacharparenright}{\kern0pt}{\isacharparenright}{\kern0pt}}%
}%
\SNIP{Hybrids-Paper-Statements:thm:gml-der-mor-mPair-0}{%
\isakeywordONE{thm}\isamarkupfalse%
\ gml{\isacharunderscore}{\kern0pt}der{\isacharunderscore}{\kern0pt}mor{\isacharunderscore}{\kern0pt}mPair%
\isanewline%
}%
\SNIP{Hybrids-Paper-Statements:thm:gml-der-mor-mPair-1}{%
\isa{{\isasymlbrakk}\isaconst{gml{\isacharunderscore}{\kern0pt}derF}\ \isavar{n}\ {\isacharparenleft}{\kern0pt}\isaconst{JTy}\ \isavar{{\isasymGamma}}\ \isavar{A}{\isacharparenright}{\kern0pt}{\isacharsemicolon}{\kern0pt}\ \isaconst{gml{\isacharunderscore}{\kern0pt}derF}\ \isavar{n}\ {\isacharparenleft}{\kern0pt}\isaconst{JTy}\ {\isacharparenleft}{\kern0pt}\isavar{A}\ {\isacharhash}{\kern0pt}\ \isavar{{\isasymGamma}}{\isacharparenright}{\kern0pt}\ \isavar{B}{\isacharparenright}{\kern0pt}{\isasymrbrakk}\ {\isasymLongrightarrow}\ \isaconst{gml{\isacharunderscore}{\kern0pt}derF}\ \isavar{n}\ {\isacharparenleft}{\kern0pt}\isaconst{JMor}\ {\isacharparenleft}{\kern0pt}\isavar{B}\ {\isacharhash}{\kern0pt}\ \isavar{A}\ {\isacharhash}{\kern0pt}\ \isavar{{\isasymGamma}}{\isacharparenright}{\kern0pt}\ {\isacharparenleft}{\kern0pt}\isaconst{case{\isacharunderscore}{\kern0pt}nat}\ {\isacharparenleft}{\kern0pt}\isaconst{gmlPair}\ {\isacharparenleft}{\kern0pt}\isaconst{gml{\isacharunderscore}{\kern0pt}wk}\ {\isadigit{0}}{\isacharparenright}{\kern0pt}\ {\isacharparenleft}{\kern0pt}\isaconst{gmlV}\ {\isadigit{0}}{\isacharparenright}{\kern0pt}{\isacharparenright}{\kern0pt}\ {\isacharparenleft}{\kern0pt}{\isasymlambda}\isabound{i}{\isachardot}{\kern0pt}\ \isaconst{gml{\isacharunderscore}{\kern0pt}wk}\ {\isacharparenleft}{\kern0pt}\isaconst{Suc}\ \isabound{i}{\isacharparenright}{\kern0pt}{\isacharparenright}{\kern0pt}{\isacharparenright}{\kern0pt}\ {\isacharparenleft}{\kern0pt}\isaconst{gmlSig}\ \isavar{A}\ \isavar{B}\ {\isacharhash}{\kern0pt}\ \isavar{{\isasymGamma}}{\isacharparenright}{\kern0pt}{\isacharparenright}{\kern0pt}}%
}%
\SNIP{Hybrids-Paper-Statements:thm:gml-der-mor-mSuc-0}{%
\isakeywordONE{thm}\isamarkupfalse%
\ gml{\isacharunderscore}{\kern0pt}der{\isacharunderscore}{\kern0pt}mor{\isacharunderscore}{\kern0pt}mSuc%
\isanewline%
}%
\SNIP{Hybrids-Paper-Statements:thm:gml-der-mor-mSuc-1}{%
\isa{\isaconst{gml{\isacharunderscore}{\kern0pt}der}\ {\isacharparenleft}{\kern0pt}\isaconst{JTy}\ {\isacharparenleft}{\kern0pt}\isaconst{gmlNat}\ {\isacharhash}{\kern0pt}\ \isavar{{\isasymGamma}}{\isacharparenright}{\kern0pt}\ \isavar{C}{\isacharparenright}{\kern0pt}\ {\isasymLongrightarrow}\ \isaconst{gml{\isacharunderscore}{\kern0pt}der}\ {\isacharparenleft}{\kern0pt}\isaconst{JMor}\ {\isacharparenleft}{\kern0pt}\isavar{C}\ {\isacharhash}{\kern0pt}\ \isaconst{gmlNat}\ {\isacharhash}{\kern0pt}\ \isavar{{\isasymGamma}}{\isacharparenright}{\kern0pt}\ {\isacharparenleft}{\kern0pt}\isaconst{case{\isacharunderscore}{\kern0pt}nat}\ {\isacharparenleft}{\kern0pt}\isaconst{gmlSuc}\ {\isacharparenleft}{\kern0pt}\isaconst{gml{\isacharunderscore}{\kern0pt}wk}\ {\isadigit{0}}{\isacharparenright}{\kern0pt}{\isacharparenright}{\kern0pt}\ {\isacharparenleft}{\kern0pt}{\isasymlambda}\isabound{i}{\isachardot}{\kern0pt}\ \isaconst{gml{\isacharunderscore}{\kern0pt}wk}\ {\isacharparenleft}{\kern0pt}\isaconst{Suc}\ \isabound{i}{\isacharparenright}{\kern0pt}{\isacharparenright}{\kern0pt}{\isacharparenright}{\kern0pt}\ {\isacharparenleft}{\kern0pt}\isaconst{gmlNat}\ {\isacharhash}{\kern0pt}\ \isavar{{\isasymGamma}}{\isacharparenright}{\kern0pt}{\isacharparenright}{\kern0pt}}%
}%
\SNIP{Hybrids-Paper-Statements:thm:gml-der-mor-prefix-0}{%
\isakeywordONE{thm}\isamarkupfalse%
\ gml{\isacharunderscore}{\kern0pt}der{\isacharunderscore}{\kern0pt}mor{\isacharunderscore}{\kern0pt}prefix%
\isanewline%
}%
\SNIP{Hybrids-Paper-Statements:thm:gml-der-mor-prefix-1}{%
\isa{{\isasymlbrakk}\isaconst{gml{\isacharunderscore}{\kern0pt}derF}\ \isavar{n}\ {\isacharparenleft}{\kern0pt}\isaconst{JMor}\ \isavar{{\isasymDelta}}\ {\isacharparenleft}{\kern0pt}{\isasymlambda}\isabound{i}{\isachardot}{\kern0pt}\ \isavar{{\isasymsigma}}\ {\isacharparenleft}{\kern0pt}\isavar{k}\ {\isacharplus}{\kern0pt}\ \isabound{i}{\isacharparenright}{\kern0pt}{\isacharparenright}{\kern0pt}\ {\isacharparenleft}{\kern0pt}\isaconst{drop}\ \isavar{k}\ \isavar{{\isasymGamma}}{\isacharparenright}{\kern0pt}{\isacharparenright}{\kern0pt}{\isacharsemicolon}{\kern0pt}\ \isavar{k}\ {\isasymle}\ \isaconst{length}\ \isavar{{\isasymGamma}}{\isacharsemicolon}{\kern0pt}\ {\isasymAnd}\isabound{i}{\isachardot}{\kern0pt}\ \isabound{i}\ {\isacharless}{\kern0pt}\ \isavar{k}\ {\isasymLongrightarrow}\ \isaconst{gml{\isacharunderscore}{\kern0pt}derF}\ \isavar{n}\ {\isacharparenleft}{\kern0pt}\isaconst{JEl}\ \isavar{{\isasymDelta}}\ {\isacharparenleft}{\kern0pt}\isavar{{\isasymsigma}}\ \isabound{i}{\isacharparenright}{\kern0pt}\ {\isacharparenleft}{\kern0pt}\isaconst{gml{\isacharunderscore}{\kern0pt}subT}\ {\isacharparenleft}{\kern0pt}{\isasymlambda}\isabound{j}{\isachardot}{\kern0pt}\ \isavar{{\isasymsigma}}\ {\isacharparenleft}{\kern0pt}\isaconst{Suc}\ {\isacharparenleft}{\kern0pt}\isabound{i}\ {\isacharplus}{\kern0pt}\ \isabound{j}{\isacharparenright}{\kern0pt}{\isacharparenright}{\kern0pt}{\isacharparenright}{\kern0pt}\ {\isacharparenleft}{\kern0pt}\isavar{{\isasymGamma}}\ {\isacharbang}{\kern0pt}\ \isabound{i}{\isacharparenright}{\kern0pt}{\isacharparenright}{\kern0pt}{\isacharparenright}{\kern0pt}{\isasymrbrakk}\ {\isasymLongrightarrow}\ \isaconst{gml{\isacharunderscore}{\kern0pt}derF}\ \isavar{n}\ {\isacharparenleft}{\kern0pt}\isaconst{JMor}\ \isavar{{\isasymDelta}}\ \isavar{{\isasymsigma}}\ \isavar{{\isasymGamma}}{\isacharparenright}{\kern0pt}}%
}%
\SNIP{Hybrids-Paper-Statements:thm:gml-der-mor-wk1-0}{%
\isakeywordONE{thm}\isamarkupfalse%
\ gml{\isacharunderscore}{\kern0pt}der{\isacharunderscore}{\kern0pt}mor{\isacharunderscore}{\kern0pt}wk{\isadigit{1}}%
\isanewline%
}%
\SNIP{Hybrids-Paper-Statements:thm:gml-der-mor-wk1-1}{%
\isa{{\isasymlbrakk}\isaconst{gml{\isacharunderscore}{\kern0pt}derF}\ \isavar{n}\ {\isacharparenleft}{\kern0pt}\isaconst{JTy}\ \isavar{{\isasymGamma}}\ \isavar{A}{\isacharparenright}{\kern0pt}{\isacharsemicolon}{\kern0pt}\ \isaconst{gml{\isacharunderscore}{\kern0pt}derF}\ \isavar{n}\ {\isacharparenleft}{\kern0pt}\isaconst{JTy}\ \isavar{{\isasymGamma}}\ \isavar{B}{\isacharparenright}{\kern0pt}{\isasymrbrakk}\ {\isasymLongrightarrow}\ \isaconst{gml{\isacharunderscore}{\kern0pt}derF}\ \isavar{n}\ {\isacharparenleft}{\kern0pt}\isaconst{JMor}\ {\isacharparenleft}{\kern0pt}\isaconst{gml{\isacharunderscore}{\kern0pt}liftT}\ \isavar{A}\ {\isacharhash}{\kern0pt}\ \isavar{B}\ {\isacharhash}{\kern0pt}\ \isavar{{\isasymGamma}}{\isacharparenright}{\kern0pt}\ {\isacharparenleft}{\kern0pt}\isaconst{gml{\isacharunderscore}{\kern0pt}upS}\ \isaconst{gml{\isacharunderscore}{\kern0pt}wk}{\isacharparenright}{\kern0pt}\ {\isacharparenleft}{\kern0pt}\isavar{A}\ {\isacharhash}{\kern0pt}\ \isavar{{\isasymGamma}}{\isacharparenright}{\kern0pt}{\isacharparenright}{\kern0pt}}%
}%
\SNIP{Hybrids-Paper-Statements:thm:gml-der-wk1Ty-0}{%
\isakeywordONE{thm}\isamarkupfalse%
\ gml{\isacharunderscore}{\kern0pt}der{\isacharunderscore}{\kern0pt}wk{\isadigit{1}}Ty%
\isanewline%
}%
\SNIP{Hybrids-Paper-Statements:thm:gml-der-wk1Ty-1}{%
\isa{{\isasymlbrakk}\isaconst{gml{\isacharunderscore}{\kern0pt}derF}\ \isavar{n}\ {\isacharparenleft}{\kern0pt}\isaconst{JTy}\ {\isacharparenleft}{\kern0pt}\isavar{A}\ {\isacharhash}{\kern0pt}\ \isavar{{\isasymGamma}}{\isacharparenright}{\kern0pt}\ \isavar{C}{\isacharparenright}{\kern0pt}{\isacharsemicolon}{\kern0pt}\ \isaconst{gml{\isacharunderscore}{\kern0pt}derF}\ \isavar{n}\ {\isacharparenleft}{\kern0pt}\isaconst{JTy}\ \isavar{{\isasymGamma}}\ \isavar{A}{\isacharparenright}{\kern0pt}{\isacharsemicolon}{\kern0pt}\ \isaconst{gml{\isacharunderscore}{\kern0pt}derF}\ \isavar{n}\ {\isacharparenleft}{\kern0pt}\isaconst{JTy}\ \isavar{{\isasymGamma}}\ \isavar{B}{\isacharparenright}{\kern0pt}{\isasymrbrakk}\ {\isasymLongrightarrow}\ \isaconst{gml{\isacharunderscore}{\kern0pt}derF}\ \isavar{n}\ {\isacharparenleft}{\kern0pt}\isaconst{JTy}\ {\isacharparenleft}{\kern0pt}\isaconst{gml{\isacharunderscore}{\kern0pt}liftT}\ \isavar{A}\ {\isacharhash}{\kern0pt}\ \isavar{B}\ {\isacharhash}{\kern0pt}\ \isavar{{\isasymGamma}}{\isacharparenright}{\kern0pt}\ {\isacharparenleft}{\kern0pt}\isaconst{gml{\isacharunderscore}{\kern0pt}renT}\ {\isacharparenleft}{\kern0pt}\isaconst{gml{\isacharunderscore}{\kern0pt}upR}\ \isaconst{Suc}{\isacharparenright}{\kern0pt}\ \isavar{C}{\isacharparenright}{\kern0pt}{\isacharparenright}{\kern0pt}}%
}%
\SNIP{Hybrids-Paper-Statements:thm:gml-der-wkEl-0}{%
\isakeywordONE{thm}\isamarkupfalse%
\ gml{\isacharunderscore}{\kern0pt}der{\isacharunderscore}{\kern0pt}wkEl%
\isanewline%
}%
\SNIP{Hybrids-Paper-Statements:thm:gml-der-wkEl-1}{%
\isa{{\isasymlbrakk}\isaconst{gml{\isacharunderscore}{\kern0pt}derF}\ \isavar{n}\ {\isacharparenleft}{\kern0pt}\isaconst{JEl}\ \isavar{{\isasymGamma}}\ \isavar{a}\ \isavar{A}{\isacharparenright}{\kern0pt}{\isacharsemicolon}{\kern0pt}\ \isaconst{gml{\isacharunderscore}{\kern0pt}derF}\ \isavar{n}\ {\isacharparenleft}{\kern0pt}\isaconst{JTy}\ \isavar{{\isasymGamma}}\ \isavar{B}{\isacharparenright}{\kern0pt}{\isasymrbrakk}\ {\isasymLongrightarrow}\ \isaconst{gml{\isacharunderscore}{\kern0pt}derF}\ \isavar{n}\ {\isacharparenleft}{\kern0pt}\isaconst{JEl}\ {\isacharparenleft}{\kern0pt}\isavar{B}\ {\isacharhash}{\kern0pt}\ \isavar{{\isasymGamma}}{\isacharparenright}{\kern0pt}\ {\isacharparenleft}{\kern0pt}\isaconst{gml{\isacharunderscore}{\kern0pt}liftO}\ \isavar{a}{\isacharparenright}{\kern0pt}\ {\isacharparenleft}{\kern0pt}\isaconst{gml{\isacharunderscore}{\kern0pt}liftT}\ \isavar{A}{\isacharparenright}{\kern0pt}{\isacharparenright}{\kern0pt}}%
}%
\SNIP{Hybrids-Paper-Statements:thm:gml-der-wkTy-0}{%
\isakeywordONE{thm}\isamarkupfalse%
\ gml{\isacharunderscore}{\kern0pt}der{\isacharunderscore}{\kern0pt}wkTy%
\isanewline%
}%
\SNIP{Hybrids-Paper-Statements:thm:gml-der-wkTy-1}{%
\isa{{\isasymlbrakk}\isaconst{gml{\isacharunderscore}{\kern0pt}derF}\ \isavar{n}\ {\isacharparenleft}{\kern0pt}\isaconst{JTy}\ \isavar{{\isasymGamma}}\ \isavar{A}{\isacharparenright}{\kern0pt}{\isacharsemicolon}{\kern0pt}\ \isaconst{gml{\isacharunderscore}{\kern0pt}derF}\ \isavar{n}\ {\isacharparenleft}{\kern0pt}\isaconst{JTy}\ \isavar{{\isasymGamma}}\ \isavar{B}{\isacharparenright}{\kern0pt}{\isasymrbrakk}\ {\isasymLongrightarrow}\ \isaconst{gml{\isacharunderscore}{\kern0pt}derF}\ \isavar{n}\ {\isacharparenleft}{\kern0pt}\isaconst{JTy}\ {\isacharparenleft}{\kern0pt}\isavar{B}\ {\isacharhash}{\kern0pt}\ \isavar{{\isasymGamma}}{\isacharparenright}{\kern0pt}\ {\isacharparenleft}{\kern0pt}\isaconst{gml{\isacharunderscore}{\kern0pt}liftT}\ \isavar{A}{\isacharparenright}{\kern0pt}{\isacharparenright}{\kern0pt}}%
}%
\SNIP{Hybrids-Paper-Statements:thm:gml-der-wkTyEq-0}{%
\isakeywordONE{thm}\isamarkupfalse%
\ gml{\isacharunderscore}{\kern0pt}der{\isacharunderscore}{\kern0pt}wkTyEq%
\isanewline%
}%
\SNIP{Hybrids-Paper-Statements:thm:gml-der-wkTyEq-1}{%
\isa{{\isasymlbrakk}\isaconst{gml{\isacharunderscore}{\kern0pt}derF}\ \isavar{n}\ {\isacharparenleft}{\kern0pt}\isaconst{JTyEq}\ \isavar{{\isasymGamma}}\ \isavar{A}\ \isavar{A{\isacharprime}{\kern0pt}}{\isacharparenright}{\kern0pt}{\isacharsemicolon}{\kern0pt}\ \isaconst{gml{\isacharunderscore}{\kern0pt}derF}\ \isavar{n}\ {\isacharparenleft}{\kern0pt}\isaconst{JTy}\ \isavar{{\isasymGamma}}\ \isavar{B}{\isacharparenright}{\kern0pt}{\isasymrbrakk}\ {\isasymLongrightarrow}\ \isaconst{gml{\isacharunderscore}{\kern0pt}derF}\ \isavar{n}\ {\isacharparenleft}{\kern0pt}\isaconst{JTyEq}\ {\isacharparenleft}{\kern0pt}\isavar{B}\ {\isacharhash}{\kern0pt}\ \isavar{{\isasymGamma}}{\isacharparenright}{\kern0pt}\ {\isacharparenleft}{\kern0pt}\isaconst{gml{\isacharunderscore}{\kern0pt}liftT}\ \isavar{A}{\isacharparenright}{\kern0pt}\ {\isacharparenleft}{\kern0pt}\isaconst{gml{\isacharunderscore}{\kern0pt}liftT}\ \isavar{A{\isacharprime}{\kern0pt}}{\isacharparenright}{\kern0pt}{\isacharparenright}{\kern0pt}}%
}%
\SNIP{Hybrids-Paper-Statements:thm:gml-ex-eta-0}{%
\isakeywordONE{thm}\isamarkupfalse%
\ gml{\isacharunderscore}{\kern0pt}ex{\isacharunderscore}{\kern0pt}eta%
\isanewline%
}%
\SNIP{Hybrids-Paper-Statements:thm:gml-ex-eta-1}{%
\isa{\isaconst{gml{\isacharunderscore}{\kern0pt}der}\ {\isacharparenleft}{\kern0pt}\isaconst{JElEq}\ {\isacharbrackleft}{\kern0pt}{\isacharbrackright}{\kern0pt}\ {\isacharparenleft}{\kern0pt}\isaconst{gmlLam}\ \isaconst{gmlNat}\ {\isacharparenleft}{\kern0pt}\isaconst{gmlApp}\ {\isacharparenleft}{\kern0pt}\isaconst{gml{\isacharunderscore}{\kern0pt}liftO}\ \isaconst{gpg{\isacharunderscore}{\kern0pt}ctl{\isacharunderscore}{\kern0pt}idf}{\isacharparenright}{\kern0pt}\ {\isacharparenleft}{\kern0pt}\isaconst{gmlV}\ {\isadigit{0}}{\isacharparenright}{\kern0pt}{\isacharparenright}{\kern0pt}{\isacharparenright}{\kern0pt}\ \isaconst{gpg{\isacharunderscore}{\kern0pt}ctl{\isacharunderscore}{\kern0pt}idf}\ \isaconst{gpg{\isacharunderscore}{\kern0pt}ctl{\isacharunderscore}{\kern0pt}PiNN}{\isacharparenright}{\kern0pt}}%
}%
\SNIP{Hybrids-Paper-Statements:thm:gml-ex-rec-0}{%
\isakeywordONE{thm}\isamarkupfalse%
\ gml{\isacharunderscore}{\kern0pt}ex{\isacharunderscore}{\kern0pt}rec%
\isanewline%
}%
\SNIP{Hybrids-Paper-Statements:thm:gml-ex-rec-1}{%
\isa{\isaconst{gml{\isacharunderscore}{\kern0pt}der}\ {\isacharparenleft}{\kern0pt}\isaconst{JElEq}\ {\isacharbrackleft}{\kern0pt}{\isacharbrackright}{\kern0pt}\ {\isacharparenleft}{\kern0pt}\isaconst{gmk{\isacharunderscore}{\kern0pt}ex{\isacharunderscore}{\kern0pt}R}\ {\isacharparenleft}{\kern0pt}\isaconst{gmlSuc}\ \isaconst{gmlZero}{\isacharparenright}{\kern0pt}{\isacharparenright}{\kern0pt}\ {\isacharparenleft}{\kern0pt}\isaconst{gmlSuc}\ \isaconst{gmlZero}{\isacharparenright}{\kern0pt}\ \isaconst{gmlNat}{\isacharparenright}{\kern0pt}}%
}%
\SNIP{Hybrids-Paper-Statements:thm:gml-nf-caseL-0}{%
\isakeywordONE{thm}\isamarkupfalse%
\ gml{\isacharunderscore}{\kern0pt}nf{\isacharunderscore}{\kern0pt}caseL%
\isanewline%
}%
\SNIP{Hybrids-Paper-Statements:thm:gml-nf-caseL-1}{%
\isa{\isaconst{gml{\isacharunderscore}{\kern0pt}instT}\ \isavar{a}\ {\isacharparenleft}{\kern0pt}\isaconst{gml{\isacharunderscore}{\kern0pt}mInl}\ \isavar{C}{\isacharparenright}{\kern0pt}\ {\isacharequal}{\kern0pt}\ \isaconst{gml{\isacharunderscore}{\kern0pt}instT}\ {\isacharparenleft}{\kern0pt}\isaconst{gmlInl}\ \isavar{a}{\isacharparenright}{\kern0pt}\ \isavar{C}}%
}%
\SNIP{Hybrids-Paper-Statements:thm:gml-nf-caseR-0}{%
\isakeywordONE{thm}\isamarkupfalse%
\ gml{\isacharunderscore}{\kern0pt}nf{\isacharunderscore}{\kern0pt}caseR%
\isanewline%
}%
\SNIP{Hybrids-Paper-Statements:thm:gml-nf-caseR-1}{%
\isa{\isaconst{gml{\isacharunderscore}{\kern0pt}instT}\ \isavar{a}\ {\isacharparenleft}{\kern0pt}\isaconst{gml{\isacharunderscore}{\kern0pt}mInr}\ \isavar{C}{\isacharparenright}{\kern0pt}\ {\isacharequal}{\kern0pt}\ \isaconst{gml{\isacharunderscore}{\kern0pt}instT}\ {\isacharparenleft}{\kern0pt}\isaconst{gmlInr}\ \isavar{a}{\isacharparenright}{\kern0pt}\ \isavar{C}}%
}%
\SNIP{Hybrids-Paper-Statements:thm:gml-nf-eta-0}{%
\isakeywordONE{thm}\isamarkupfalse%
\ gml{\isacharunderscore}{\kern0pt}nf{\isacharunderscore}{\kern0pt}eta%
\isanewline%
}%
\SNIP{Hybrids-Paper-Statements:thm:gml-nf-eta-1}{%
\isa{\isaconst{gml{\isacharunderscore}{\kern0pt}instT}\ {\isacharparenleft}{\kern0pt}\isaconst{gmlV}\ {\isadigit{0}}{\isacharparenright}{\kern0pt}\ {\isacharparenleft}{\kern0pt}\isaconst{gml{\isacharunderscore}{\kern0pt}renT}\ {\isacharparenleft}{\kern0pt}\isaconst{gml{\isacharunderscore}{\kern0pt}upR}\ \isaconst{Suc}{\isacharparenright}{\kern0pt}\ \isavar{B}{\isacharparenright}{\kern0pt}\ {\isacharequal}{\kern0pt}\ \isavar{B}}%
}%
\SNIP{Hybrids-Paper-Statements:thm:gml-nf-recS-0}{%
\isakeywordONE{thm}\isamarkupfalse%
\ gml{\isacharunderscore}{\kern0pt}nf{\isacharunderscore}{\kern0pt}recS%
\isanewline%
}%
\SNIP{Hybrids-Paper-Statements:thm:gml-nf-recS-1}{%
\isa{\isaconst{gml{\isacharunderscore}{\kern0pt}subT}\ {\isacharparenleft}{\kern0pt}\isaconst{case{\isacharunderscore}{\kern0pt}nat}\ \isavar{r}\ {\isacharparenleft}{\kern0pt}\isaconst{case{\isacharunderscore}{\kern0pt}nat}\ \isavar{m}\ \isaconst{gmlV}{\isacharparenright}{\kern0pt}{\isacharparenright}{\kern0pt}\ {\isacharparenleft}{\kern0pt}\isaconst{gml{\isacharunderscore}{\kern0pt}mSuc}\ \isavar{C}{\isacharparenright}{\kern0pt}\ {\isacharequal}{\kern0pt}\ \isaconst{gml{\isacharunderscore}{\kern0pt}instT}\ {\isacharparenleft}{\kern0pt}\isaconst{gmlSuc}\ \isavar{m}{\isacharparenright}{\kern0pt}\ \isavar{C}}%
}%
\SNIP{Hybrids-Paper-Statements:thm:gml-nf-splBeta-0}{%
\isakeywordONE{thm}\isamarkupfalse%
\ gml{\isacharunderscore}{\kern0pt}nf{\isacharunderscore}{\kern0pt}splBeta%
\isanewline%
}%
\SNIP{Hybrids-Paper-Statements:thm:gml-nf-splBeta-1}{%
\isa{\isaconst{gml{\isacharunderscore}{\kern0pt}subT}\ {\isacharparenleft}{\kern0pt}\isaconst{case{\isacharunderscore}{\kern0pt}nat}\ \isavar{b}\ {\isacharparenleft}{\kern0pt}\isaconst{case{\isacharunderscore}{\kern0pt}nat}\ \isavar{a}\ \isaconst{gmlV}{\isacharparenright}{\kern0pt}{\isacharparenright}{\kern0pt}\ {\isacharparenleft}{\kern0pt}\isaconst{gml{\isacharunderscore}{\kern0pt}mPair}\ \isavar{C}{\isacharparenright}{\kern0pt}\ {\isacharequal}{\kern0pt}\ \isaconst{gml{\isacharunderscore}{\kern0pt}instT}\ {\isacharparenleft}{\kern0pt}\isaconst{gmlPair}\ \isavar{a}\ \isavar{b}{\isacharparenright}{\kern0pt}\ \isavar{C}}%
}%
\SNIP{Hybrids-Paper-Statements:thm:gml-phi-inst-0}{%
\isakeywordONE{thm}\isamarkupfalse%
\ gml{\isacharunderscore}{\kern0pt}phi{\isacharunderscore}{\kern0pt}inst%
\isanewline%
}%
\SNIP{Hybrids-Paper-Statements:thm:gml-phi-inst-1}{%
\isa{\isaconst{gml{\isacharunderscore}{\kern0pt}phi}\ {\isacharparenleft}{\kern0pt}\isaconst{gml{\isacharunderscore}{\kern0pt}instT}\ \isavar{a}\ \isavar{B}{\isacharparenright}{\kern0pt}\ {\isacharequal}{\kern0pt}\ \isaconst{gml{\isacharunderscore}{\kern0pt}phi}\ \isavar{B}\isasep\isanewline%
}%
\SNIP{Hybrids-Paper-Statements:thm:gml-phi-inst-2}{%
\isaconst{gml{\isacharunderscore}{\kern0pt}phi}\ {\isacharparenleft}{\kern0pt}\isaconst{gml{\isacharunderscore}{\kern0pt}mPair}\ \isavar{C}{\isacharparenright}{\kern0pt}\ {\isacharequal}{\kern0pt}\ \isaconst{gml{\isacharunderscore}{\kern0pt}phi}\ \isavar{C}\isasep\isanewline%
}%
\SNIP{Hybrids-Paper-Statements:thm:gml-phi-inst-3}{%
\isaconst{gml{\isacharunderscore}{\kern0pt}phi}\ {\isacharparenleft}{\kern0pt}\isaconst{gml{\isacharunderscore}{\kern0pt}mInl}\ \isavar{C}{\isacharparenright}{\kern0pt}\ {\isacharequal}{\kern0pt}\ \isaconst{gml{\isacharunderscore}{\kern0pt}phi}\ \isavar{C}\isasep\isanewline%
}%
\SNIP{Hybrids-Paper-Statements:thm:gml-phi-inst-4}{%
\isaconst{gml{\isacharunderscore}{\kern0pt}phi}\ {\isacharparenleft}{\kern0pt}\isaconst{gml{\isacharunderscore}{\kern0pt}mInr}\ \isavar{C}{\isacharparenright}{\kern0pt}\ {\isacharequal}{\kern0pt}\ \isaconst{gml{\isacharunderscore}{\kern0pt}phi}\ \isavar{C}\isasep\isanewline%
}%
\SNIP{Hybrids-Paper-Statements:thm:gml-phi-inst-5}{%
\isaconst{gml{\isacharunderscore}{\kern0pt}phi}\ {\isacharparenleft}{\kern0pt}\isaconst{gml{\isacharunderscore}{\kern0pt}mSuc}\ \isavar{C}{\isacharparenright}{\kern0pt}\ {\isacharequal}{\kern0pt}\ \isaconst{gml{\isacharunderscore}{\kern0pt}phi}\ \isavar{C}}%
}%
\SNIP{Hybrids-Paper-Statements:thm:gml-phi-not-der-0}{%
\isakeywordONE{thm}\isamarkupfalse%
\ gml{\isacharunderscore}{\kern0pt}phi{\isacharunderscore}{\kern0pt}not{\isacharunderscore}{\kern0pt}der%
\isanewline%
}%
\SNIP{Hybrids-Paper-Statements:thm:gml-phi-not-der-1}{%
\isa{{\isasymlbrakk}\isaconst{gml{\isacharunderscore}{\kern0pt}phiC}\ \isavar{{\isasymGamma}}{\isacharsemicolon}{\kern0pt}\ {\isasymnot}\ \isaconst{gml{\isacharunderscore}{\kern0pt}phi}\ \isavar{A}{\isasymrbrakk}\ {\isasymLongrightarrow}\ {\isasymnot}\ \isaconst{gml{\isacharunderscore}{\kern0pt}derF}\ \isavar{n}\ {\isacharparenleft}{\kern0pt}\isaconst{JEl}\ \isavar{{\isasymGamma}}\ \isavar{c}\ \isavar{A}{\isacharparenright}{\kern0pt}}%
}%
\SNIP{Hybrids-Paper-Statements:thm:gml-phi-renT-0}{%
\isakeywordONE{thm}\isamarkupfalse%
\ gml{\isacharunderscore}{\kern0pt}phi{\isacharunderscore}{\kern0pt}renT%
\isanewline%
}%
\SNIP{Hybrids-Paper-Statements:thm:gml-phi-renT-1}{%
\isa{\isaconst{gml{\isacharunderscore}{\kern0pt}phi}\ {\isacharparenleft}{\kern0pt}\isaconst{gml{\isacharunderscore}{\kern0pt}renT}\ \isavar{{\isasymrho}}\ \isavar{A}{\isacharparenright}{\kern0pt}\ {\isacharequal}{\kern0pt}\ \isaconst{gml{\isacharunderscore}{\kern0pt}phi}\ \isavar{A}}%
}%
\SNIP{Hybrids-Paper-Statements:thm:gml-phi-sound-0}{%
\isakeywordONE{thm}\isamarkupfalse%
\ gml{\isacharunderscore}{\kern0pt}phi{\isacharunderscore}{\kern0pt}sound%
\isanewline%
}%
\SNIP{Hybrids-Paper-Statements:thm:gml-phi-sound-1}{%
\isa{{\isasymlbrakk}\isaconst{gml{\isacharunderscore}{\kern0pt}derF}\ \isavar{n}\ {\isacharparenleft}{\kern0pt}\isaconst{JEl}\ \isavar{{\isasymGamma}}\ \isavar{a}\ \isavar{A}{\isacharparenright}{\kern0pt}{\isacharsemicolon}{\kern0pt}\ \isaconst{gml{\isacharunderscore}{\kern0pt}phiC}\ \isavar{{\isasymGamma}}{\isasymrbrakk}\ {\isasymLongrightarrow}\ \isaconst{gml{\isacharunderscore}{\kern0pt}phi}\ \isavar{A}\isasep\isanewline%
}%
\SNIP{Hybrids-Paper-Statements:thm:gml-phi-sound-2}{%
\isaconst{gml{\isacharunderscore}{\kern0pt}derF}\ \isavar{n}\ {\isacharparenleft}{\kern0pt}\isaconst{JTyEq}\ \isavar{{\isasymGamma}}\ \isavar{A}\ \isavar{B}{\isacharparenright}{\kern0pt}\ {\isasymLongrightarrow}\ \isaconst{gml{\isacharunderscore}{\kern0pt}phi}\ \isavar{A}\ {\isacharequal}{\kern0pt}\ \isaconst{gml{\isacharunderscore}{\kern0pt}phi}\ \isavar{B}\isasep\isanewline%
}%
\SNIP{Hybrids-Paper-Statements:thm:gml-phi-sound-3}{%
{\isasymlbrakk}\isaconst{gml{\isacharunderscore}{\kern0pt}derF}\ \isavar{n}\ {\isacharparenleft}{\kern0pt}\isaconst{JMor}\ \isavar{{\isasymDelta}}\ \isavar{{\isasymsigma}}\ \isavar{{\isasymGamma}}{\isacharparenright}{\kern0pt}{\isacharsemicolon}{\kern0pt}\ \isaconst{gml{\isacharunderscore}{\kern0pt}phiC}\ \isavar{{\isasymDelta}}{\isasymrbrakk}\ {\isasymLongrightarrow}\ \isaconst{gml{\isacharunderscore}{\kern0pt}phiC}\ \isavar{{\isasymGamma}}}%
}%
\SNIP{Hybrids-Paper-Statements:thm:gml-phi-subT-0}{%
\isakeywordONE{thm}\isamarkupfalse%
\ gml{\isacharunderscore}{\kern0pt}phi{\isacharunderscore}{\kern0pt}subT%
\isanewline%
}%
\SNIP{Hybrids-Paper-Statements:thm:gml-phi-subT-1}{%
\isa{\isaconst{gml{\isacharunderscore}{\kern0pt}phi}\ {\isacharparenleft}{\kern0pt}\isaconst{gml{\isacharunderscore}{\kern0pt}subT}\ \isavar{{\isasymsigma}}\ \isavar{A}{\isacharparenright}{\kern0pt}\ {\isacharequal}{\kern0pt}\ \isaconst{gml{\isacharunderscore}{\kern0pt}phi}\ \isavar{A}}%
}%
\SNIP{Hybrids-Paper-Statements:thm:gml-ren-as-sub-0}{%
\isakeywordONE{thm}\isamarkupfalse%
\ gml{\isacharunderscore}{\kern0pt}ren{\isacharunderscore}{\kern0pt}as{\isacharunderscore}{\kern0pt}sub%
\isanewline%
}%
\SNIP{Hybrids-Paper-Statements:thm:gml-ren-as-sub-1}{%
\isa{\isaconst{gml{\isacharunderscore}{\kern0pt}renT}\ \isavar{{\isasymrho}}\ \isavar{A}\ {\isacharequal}{\kern0pt}\ \isaconst{gml{\isacharunderscore}{\kern0pt}subT}\ {\isacharparenleft}{\kern0pt}{\isasymlambda}\isabound{i}{\isachardot}{\kern0pt}\ \isaconst{gmlV}\ {\isacharparenleft}{\kern0pt}\isavar{{\isasymrho}}\ \isabound{i}{\isacharparenright}{\kern0pt}{\isacharparenright}{\kern0pt}\ \isavar{A}\isasep\isanewline%
}%
\SNIP{Hybrids-Paper-Statements:thm:gml-ren-as-sub-2}{%
\isaconst{gml{\isacharunderscore}{\kern0pt}renO}\ \isavar{{\isasymrho}}\ \isavar{a}\ {\isacharequal}{\kern0pt}\ \isaconst{gml{\isacharunderscore}{\kern0pt}subO}\ {\isacharparenleft}{\kern0pt}{\isasymlambda}\isabound{i}{\isachardot}{\kern0pt}\ \isaconst{gmlV}\ {\isacharparenleft}{\kern0pt}\isavar{{\isasymrho}}\ \isabound{i}{\isacharparenright}{\kern0pt}{\isacharparenright}{\kern0pt}\ \isavar{a}}%
}%
\SNIP{Hybrids-Paper-Statements:thm:gml-sets-fin-eq-0}{%
\isakeywordONE{thm}\isamarkupfalse%
\ gml{\isacharunderscore}{\kern0pt}sets{\isacharunderscore}{\kern0pt}fin{\isacharunderscore}{\kern0pt}eq%
\isanewline%
}%
\SNIP{Hybrids-Paper-Statements:thm:gml-sets-fin-eq-1}{%
\isa{\isaconst{gml{\isacharunderscore}{\kern0pt}der{\isacharunderscore}{\kern0pt}fin}\ {\isacharparenleft}{\kern0pt}\isaconst{JElEq}\ {\isacharbrackleft}{\kern0pt}{\isacharbrackright}{\kern0pt}\ {\isacharparenleft}{\kern0pt}\isaconst{gmlFinEl}\ {\isadigit{2}}\ {\isadigit{1}}{\isacharparenright}{\kern0pt}\ {\isacharparenleft}{\kern0pt}\isaconst{gmlFinEl}\ {\isadigit{2}}\ {\isadigit{1}}{\isacharparenright}{\kern0pt}\ {\isacharparenleft}{\kern0pt}\isaconst{gmlFin}\ {\isadigit{2}}{\isacharparenright}{\kern0pt}{\isacharparenright}{\kern0pt}}%
}%
\SNIP{Hybrids-Paper-Statements:thm:gml-sub-sub-0}{%
\isakeywordONE{thm}\isamarkupfalse%
\ gml{\isacharunderscore}{\kern0pt}sub{\isacharunderscore}{\kern0pt}sub%
\isanewline%
}%
\SNIP{Hybrids-Paper-Statements:thm:gml-sub-sub-1}{%
\isa{\isaconst{gml{\isacharunderscore}{\kern0pt}subT}\ \isavar{{\isasymtau}}\ {\isacharparenleft}{\kern0pt}\isaconst{gml{\isacharunderscore}{\kern0pt}subT}\ \isavar{{\isasymsigma}}\ \isavar{A}{\isacharparenright}{\kern0pt}\ {\isacharequal}{\kern0pt}\ \isaconst{gml{\isacharunderscore}{\kern0pt}subT}\ {\isacharparenleft}{\kern0pt}{\isasymlambda}\isabound{i}{\isachardot}{\kern0pt}\ \isaconst{gml{\isacharunderscore}{\kern0pt}subO}\ \isavar{{\isasymtau}}\ {\isacharparenleft}{\kern0pt}\isavar{{\isasymsigma}}\ \isabound{i}{\isacharparenright}{\kern0pt}{\isacharparenright}{\kern0pt}\ \isavar{A}\isasep\isanewline%
}%
\SNIP{Hybrids-Paper-Statements:thm:gml-sub-sub-2}{%
\isaconst{gml{\isacharunderscore}{\kern0pt}subO}\ \isavar{{\isasymtau}}\ {\isacharparenleft}{\kern0pt}\isaconst{gml{\isacharunderscore}{\kern0pt}subO}\ \isavar{{\isasymsigma}}\ \isavar{a}{\isacharparenright}{\kern0pt}\ {\isacharequal}{\kern0pt}\ \isaconst{gml{\isacharunderscore}{\kern0pt}subO}\ {\isacharparenleft}{\kern0pt}{\isasymlambda}\isabound{i}{\isachardot}{\kern0pt}\ \isaconst{gml{\isacharunderscore}{\kern0pt}subO}\ \isavar{{\isasymtau}}\ {\isacharparenleft}{\kern0pt}\isavar{{\isasymsigma}}\ \isabound{i}{\isacharparenright}{\kern0pt}{\isacharparenright}{\kern0pt}\ \isavar{a}}%
}%
\SNIP{Hybrids-Paper-Statements:thm:gml-sub-var-0}{%
\isakeywordONE{thm}\isamarkupfalse%
\ gml{\isacharunderscore}{\kern0pt}sub{\isacharunderscore}{\kern0pt}var%
\isanewline%
}%
\SNIP{Hybrids-Paper-Statements:thm:gml-sub-var-1}{%
\isa{\isaconst{gml{\isacharunderscore}{\kern0pt}subT}\ \isaconst{gmlV}\ \isavar{A}\ {\isacharequal}{\kern0pt}\ \isavar{A}\isasep\isanewline%
}%
\SNIP{Hybrids-Paper-Statements:thm:gml-sub-var-2}{%
\isaconst{gml{\isacharunderscore}{\kern0pt}subO}\ \isaconst{gmlV}\ \isavar{a}\ {\isacharequal}{\kern0pt}\ \isavar{a}}%
}%
\SNIP{Hybrids-Paper-Statements:thm:gml-uder-pres-0}{%
\isakeywordONE{thm}\isamarkupfalse%
\ gml{\isacharunderscore}{\kern0pt}uder{\isacharunderscore}{\kern0pt}pres%
\isanewline%
}%
\SNIP{Hybrids-Paper-Statements:thm:gml-uder-pres-1}{%
\isa{\isaconst{gml{\isacharunderscore}{\kern0pt}uderF}\ \isavar{n}\ \isavar{J}\ {\isasymLongrightarrow}\ \isaconst{gml{\isacharunderscore}{\kern0pt}upresJ}\ \isavar{n}\ \isavar{J}}%
}%
\SNIP{Hybrids-Paper-Statements:thm:gml-uex-large-0}{%
\isakeywordONE{thm}\isamarkupfalse%
\ gml{\isacharunderscore}{\kern0pt}uex{\isacharunderscore}{\kern0pt}large%
\isanewline%
}%
\SNIP{Hybrids-Paper-Statements:thm:gml-uex-large-1}{%
\isa{\isaconst{gml{\isacharunderscore}{\kern0pt}uder}\ {\isacharparenleft}{\kern0pt}\isaconst{gmluJTy}\ {\isacharbrackleft}{\kern0pt}\isaconst{gmluNat}{\isacharbrackright}{\kern0pt}\ {\isacharparenleft}{\kern0pt}\isaconst{gmluT}\ {\isacharparenleft}{\kern0pt}\isaconst{gml{\isacharunderscore}{\kern0pt}uexF}\ {\isacharparenleft}{\kern0pt}\isaconst{gmluV}\ {\isadigit{0}}{\isacharparenright}{\kern0pt}{\isacharparenright}{\kern0pt}{\isacharparenright}{\kern0pt}{\isacharparenright}{\kern0pt}}%
}%
\SNIP{Hybrids-Paper-Statements:thm:gms-gml-N0-lax-0}{%
\isakeywordONE{thm}\isamarkupfalse%
\ gms{\isacharunderscore}{\kern0pt}gml{\isacharunderscore}{\kern0pt}N{\isadigit{0}}{\isacharunderscore}{\kern0pt}lax%
\isanewline%
}%
\SNIP{Hybrids-Paper-Statements:thm:gms-gml-N0-lax-1}{%
\isa{{\isasymnexists}\isabound{c}{\isachardot}{\kern0pt}\ \isaconst{gms{\isacharunderscore}{\kern0pt}der{\isacharunderscore}{\kern0pt}noU}\ {\isacharparenleft}{\kern0pt}\isaconst{gmsJEl}\ {\isacharbrackleft}{\kern0pt}{\isacharbrackright}{\kern0pt}\ \isabound{c}\ {\isacharparenleft}{\kern0pt}\isaconst{gmsFin}\ {\isadigit{0}}{\isacharparenright}{\kern0pt}{\isacharparenright}{\kern0pt}\ {\isasymLongrightarrow}\ {\isasymnexists}\isabound{c}{\isachardot}{\kern0pt}\ \isaconst{gml{\isacharunderscore}{\kern0pt}der}\ {\isacharparenleft}{\kern0pt}\isaconst{JEl}\ {\isacharbrackleft}{\kern0pt}{\isacharbrackright}{\kern0pt}\ \isabound{c}\ {\isacharparenleft}{\kern0pt}\isaconst{gmlFin}\ {\isadigit{0}}{\isacharparenright}{\kern0pt}{\isacharparenright}{\kern0pt}}%
}%
\SNIP{Hybrids-Paper-Statements:thm:gms-gml-iCtx-0}{%
\isakeywordONE{thm}\isamarkupfalse%
\ gms{\isacharunderscore}{\kern0pt}gml{\isacharunderscore}{\kern0pt}iCtx%
\isanewline%
}%
\SNIP{Hybrids-Paper-Statements:thm:gms-gml-iCtx-1}{%
\isa{\isaconst{gms{\isacharunderscore}{\kern0pt}gml{\isacharunderscore}{\kern0pt}vctx}\ \isavar{{\isasymGamma}}\ {\isasymLongrightarrow}\ \isaconst{gmsLA{\isachardot}{\kern0pt}gms{\isacharunderscore}{\kern0pt}iCtx}\ \isavar{{\isasymGamma}}}%
}%
\SNIP{Hybrids-Paper-Statements:thm:gms-phi-gml-N0-0}{%
\isakeywordONE{thm}\isamarkupfalse%
\ gms{\isacharunderscore}{\kern0pt}phi{\isacharunderscore}{\kern0pt}gml{\isacharunderscore}{\kern0pt}N{\isadigit{0}}%
\isanewline%
}%
\SNIP{Hybrids-Paper-Statements:thm:gms-phi-gml-N0-1}{%
\isa{{\isasymnexists}\isabound{c}{\isachardot}{\kern0pt}\ \isaconst{gml{\isacharunderscore}{\kern0pt}der}\ {\isacharparenleft}{\kern0pt}\isaconst{JEl}\ {\isacharbrackleft}{\kern0pt}{\isacharbrackright}{\kern0pt}\ \isabound{c}\ {\isacharparenleft}{\kern0pt}\isaconst{gmlFin}\ {\isadigit{0}}{\isacharparenright}{\kern0pt}{\isacharparenright}{\kern0pt}}%
}%
\SNIP{Hybrids-Paper-Statements:thm:gms-phi-not-der-lax-0}{%
\isakeywordONE{thm}\isamarkupfalse%
\ gms{\isacharunderscore}{\kern0pt}phi{\isacharunderscore}{\kern0pt}not{\isacharunderscore}{\kern0pt}der{\isacharunderscore}{\kern0pt}lax%
\isanewline%
}%
\SNIP{Hybrids-Paper-Statements:thm:gms-phi-not-der-lax-1}{%
\isa{{\isasymlbrakk}\isaconst{gms{\isacharunderscore}{\kern0pt}phiC}\ \isavar{{\isasymGamma}}{\isacharsemicolon}{\kern0pt}\ {\isasymnot}\ \isaconst{gms{\isacharunderscore}{\kern0pt}phi}\ \isavar{A}{\isasymrbrakk}\ {\isasymLongrightarrow}\ {\isasymnot}\ \isaconst{gms{\isacharunderscore}{\kern0pt}der{\isacharunderscore}{\kern0pt}noU}\ {\isacharparenleft}{\kern0pt}\isaconst{gmsJEl}\ \isavar{{\isasymGamma}}\ \isavar{c}\ \isavar{A}{\isacharparenright}{\kern0pt}}%
}%
\SNIP{Hybrids-Paper-Statements:thm:gms-phi-not-der-strict-0}{%
\isakeywordONE{thm}\isamarkupfalse%
\ gms{\isacharunderscore}{\kern0pt}phi{\isacharunderscore}{\kern0pt}not{\isacharunderscore}{\kern0pt}der{\isacharunderscore}{\kern0pt}strict%
\isanewline%
}%
\SNIP{Hybrids-Paper-Statements:thm:gms-phi-not-der-strict-1}{%
\isa{{\isasymlbrakk}\isaconst{gms{\isacharunderscore}{\kern0pt}phiC}\ \isavar{{\isasymGamma}}{\isacharsemicolon}{\kern0pt}\ {\isasymnot}\ \isaconst{gms{\isacharunderscore}{\kern0pt}phi}\ \isavar{A}{\isasymrbrakk}\ {\isasymLongrightarrow}\ {\isasymnot}\ \isaconst{gms{\isacharunderscore}{\kern0pt}jEl}\ \isaconst{False}\ \isavar{{\isasymGamma}}\ \isavar{c}\ \isavar{A}}%
}%
\SNIP{Hybrids-Paper-Statements:thm:gms-phi-sound-0}{%
\isakeywordONE{thm}\isamarkupfalse%
\ gms{\isacharunderscore}{\kern0pt}phi{\isacharunderscore}{\kern0pt}sound%
\isanewline%
}%
\SNIP{Hybrids-Paper-Statements:thm:gms-phi-sound-1}{%
\isa{{\isasymlbrakk}\isaconst{gms{\isacharunderscore}{\kern0pt}derF}\ \isavar{u}\ \isavar{J}{\isacharsemicolon}{\kern0pt}\ {\isasymnot}\ \isavar{u}{\isasymrbrakk}\ {\isasymLongrightarrow}\ \isaconst{gms{\isacharunderscore}{\kern0pt}phiJ}\ \isavar{J}}%
}%
\SNIP{Hybrids-Paper-Statements:thm:gms-sderF-lax-0}{%
\isakeywordONE{thm}\isamarkupfalse%
\ gms{\isacharunderscore}{\kern0pt}sderF{\isacharunderscore}{\kern0pt}lax%
\isanewline%
}%
\SNIP{Hybrids-Paper-Statements:thm:gms-sderF-lax-1}{%
\isa{\isaconst{gms{\isacharunderscore}{\kern0pt}sderF}\ \isavar{u}\ \isavar{J}\ {\isasymLongrightarrow}\ \isaconst{gms{\isacharunderscore}{\kern0pt}derF}\ \isavar{u}\ \isavar{J}}%
}%
\SNIP{Hybrids-Paper-Statements:thm:gms-sder-ok-0}{%
\isakeywordONE{thm}\isamarkupfalse%
\ gms{\isacharunderscore}{\kern0pt}sder{\isacharunderscore}{\kern0pt}ok%
\isanewline%
}%
\SNIP{Hybrids-Paper-Statements:thm:gms-sder-ok-1}{%
\isa{\isaconst{gms{\isacharunderscore}{\kern0pt}sderF}\ \isavar{u}\ \isavar{J}\ {\isasymLongrightarrow}\ \isaconst{gms{\isacharunderscore}{\kern0pt}jOk}\ \isavar{u}\ {\isacharparenleft}{\kern0pt}\isaconst{gms{\isacharunderscore}{\kern0pt}jctx}\ \isavar{J}{\isacharparenright}{\kern0pt}}%
}%
\SNIP{Hybrids-Paper-Statements:thm:gms-smith-L-all-0}{%
\isakeywordONE{thm}\isamarkupfalse%
\ gms{\isacharunderscore}{\kern0pt}smith{\isacharunderscore}{\kern0pt}L{\isacharunderscore}{\kern0pt}all%
\isanewline%
}%
\SNIP{Hybrids-Paper-Statements:thm:gms-smith-L-all-1}{%
\isa{\isaconst{gms{\isacharunderscore}{\kern0pt}xall}\ {\isacharparenleft}{\kern0pt}\isaconst{gms{\isacharunderscore}{\kern0pt}jOk}\ \isavar{u}{\isacharparenright}{\kern0pt}\ {\isacharparenleft}{\kern0pt}\isaconst{gms{\isacharunderscore}{\kern0pt}jTy}\ \isavar{u}{\isacharparenright}{\kern0pt}\ {\isacharparenleft}{\kern0pt}\isaconst{gms{\isacharunderscore}{\kern0pt}jTyEq}\ \isavar{u}{\isacharparenright}{\kern0pt}\ {\isacharparenleft}{\kern0pt}\isaconst{gms{\isacharunderscore}{\kern0pt}jEl}\ \isavar{u}{\isacharparenright}{\kern0pt}\ {\isacharparenleft}{\kern0pt}\isaconst{gms{\isacharunderscore}{\kern0pt}jElEq}\ \isavar{u}{\isacharparenright}{\kern0pt}\ {\isacharparenleft}{\kern0pt}{\isacharhash}{\kern0pt}{\isacharparenright}{\kern0pt}\ {\isacharbrackleft}{\kern0pt}{\isacharbrackright}{\kern0pt}\ \isaconst{gms{\isacharunderscore}{\kern0pt}subT}\ \isaconst{gms{\isacharunderscore}{\kern0pt}subO}\ \isaconst{gmsV}\ \isaconst{gml{\isacharunderscore}{\kern0pt}subT}\ \isaconst{gml{\isacharunderscore}{\kern0pt}subO}\ \isaconst{gmlV}\ \isaconst{gml{\isacharunderscore}{\kern0pt}liftT}\ \isaconst{gml{\isacharunderscore}{\kern0pt}liftO}\ \isaconst{gml{\isacharunderscore}{\kern0pt}instT}\ \isaconst{gml{\isacharunderscore}{\kern0pt}instO}\ \isaconst{gml{\isacharunderscore}{\kern0pt}inst{\isadigit{2}}O}\ \isaconst{gms{\isacharunderscore}{\kern0pt}erT}\ \isaconst{gms{\isacharunderscore}{\kern0pt}erO}\ \isaconst{gmlPi}\ \isaconst{gmlLam}\ \isaconst{gmlApp}\ \isaconst{gmsPi}\ \isaconst{gmsLam}\ \isaconst{gmsApp}\ \isaconst{gmlSig}\ \isaconst{gmlPair}\ \isaconst{gmlSpl}\ \isaconst{gml{\isacharunderscore}{\kern0pt}mPair}\ \isaconst{gmsSig}\ \isaconst{gmsPair}\ \isaconst{gmsE}\ \isaconst{gmlPlus}\ \isaconst{gmlInl}\ \isaconst{gmlInr}\ \isaconst{gmlCase}\ \isaconst{gml{\isacharunderscore}{\kern0pt}mInl}\ \isaconst{gml{\isacharunderscore}{\kern0pt}mInr}\ \isaconst{gmsPlus}\ \isaconst{gmsInl}\ \isaconst{gmsInr}\ \isaconst{gmsD}\ \isaconst{gmlId}\ \isaconst{gmlRefl}\ \isaconst{gmsId}\ \isaconst{gmsRefl}\ \isaconst{gmlFin}\ \isaconst{gmlFinEl}\ \isaconst{gmlFinRec}\ \isaconst{gmsFin}\ \isaconst{gmsFinEl}\ \isaconst{gmsFinRec}\ \isaconst{gmlNat}\ \isaconst{gmlZero}\ \isaconst{gmlSuc}\ \isaconst{gmlRec}\ \isaconst{gml{\isacharunderscore}{\kern0pt}mSuc}\ \isaconst{gmsNat}\ \isaconst{gmsZero}\ \isaconst{gmsSuc}\ \isaconst{gmsRec}}%
}%
\SNIP{Hybrids-Paper-Statements:thm:gms-smith-L-pi-0}{%
\isakeywordONE{thm}\isamarkupfalse%
\ gms{\isacharunderscore}{\kern0pt}smith{\isacharunderscore}{\kern0pt}L{\isacharunderscore}{\kern0pt}pi%
\isanewline%
}%
\SNIP{Hybrids-Paper-Statements:thm:gms-smith-L-pi-1}{%
\isa{\isaconst{gms{\isacharunderscore}{\kern0pt}xpi}\ {\isacharparenleft}{\kern0pt}\isaconst{gms{\isacharunderscore}{\kern0pt}jOk}\ \isavar{u}{\isacharparenright}{\kern0pt}\ {\isacharparenleft}{\kern0pt}\isaconst{gms{\isacharunderscore}{\kern0pt}jTy}\ \isavar{u}{\isacharparenright}{\kern0pt}\ {\isacharparenleft}{\kern0pt}\isaconst{gms{\isacharunderscore}{\kern0pt}jTyEq}\ \isavar{u}{\isacharparenright}{\kern0pt}\ {\isacharparenleft}{\kern0pt}\isaconst{gms{\isacharunderscore}{\kern0pt}jEl}\ \isavar{u}{\isacharparenright}{\kern0pt}\ {\isacharparenleft}{\kern0pt}\isaconst{gms{\isacharunderscore}{\kern0pt}jElEq}\ \isavar{u}{\isacharparenright}{\kern0pt}\ {\isacharparenleft}{\kern0pt}{\isacharhash}{\kern0pt}{\isacharparenright}{\kern0pt}\ {\isacharbrackleft}{\kern0pt}{\isacharbrackright}{\kern0pt}\ \isaconst{gms{\isacharunderscore}{\kern0pt}subT}\ \isaconst{gms{\isacharunderscore}{\kern0pt}subO}\ \isaconst{gmsV}\ \isaconst{gml{\isacharunderscore}{\kern0pt}subT}\ \isaconst{gml{\isacharunderscore}{\kern0pt}subO}\ \isaconst{gmlV}\ \isaconst{gml{\isacharunderscore}{\kern0pt}liftT}\ \isaconst{gml{\isacharunderscore}{\kern0pt}liftO}\ \isaconst{gml{\isacharunderscore}{\kern0pt}instT}\ \isaconst{gml{\isacharunderscore}{\kern0pt}instO}\ \isaconst{gml{\isacharunderscore}{\kern0pt}inst{\isadigit{2}}O}\ \isaconst{gms{\isacharunderscore}{\kern0pt}erT}\ \isaconst{gms{\isacharunderscore}{\kern0pt}erO}\ \isaconst{gmlPi}\ \isaconst{gmlLam}\ \isaconst{gmlApp}\ \isaconst{gmsPi}\ \isaconst{gmsLam}\ \isaconst{gmsApp}}%
}%
\SNIP{Hybrids-Paper-Statements:thm:gms-smith-tgt-0}{%
\isakeywordONE{thm}\isamarkupfalse%
\ gms{\isacharunderscore}{\kern0pt}smith{\isacharunderscore}{\kern0pt}tgt%
\isanewline%
}%
\SNIP{Hybrids-Paper-Statements:thm:gms-smith-tgt-1}{%
\isa{\isaconst{gms{\isacharunderscore}{\kern0pt}tgt}\ {\isacharparenleft}{\kern0pt}\isaconst{gms{\isacharunderscore}{\kern0pt}jOk}\ \isavar{u}{\isacharparenright}{\kern0pt}\ {\isacharparenleft}{\kern0pt}\isaconst{gms{\isacharunderscore}{\kern0pt}jTy}\ \isavar{u}{\isacharparenright}{\kern0pt}\ {\isacharparenleft}{\kern0pt}\isaconst{gms{\isacharunderscore}{\kern0pt}jTyEq}\ \isavar{u}{\isacharparenright}{\kern0pt}\ {\isacharparenleft}{\kern0pt}\isaconst{gms{\isacharunderscore}{\kern0pt}jEl}\ \isavar{u}{\isacharparenright}{\kern0pt}\ {\isacharparenleft}{\kern0pt}\isaconst{gms{\isacharunderscore}{\kern0pt}jElEq}\ \isavar{u}{\isacharparenright}{\kern0pt}\ {\isacharparenleft}{\kern0pt}{\isacharhash}{\kern0pt}{\isacharparenright}{\kern0pt}\ {\isacharbrackleft}{\kern0pt}{\isacharbrackright}{\kern0pt}\ \isaconst{gms{\isacharunderscore}{\kern0pt}subT}\ \isaconst{gms{\isacharunderscore}{\kern0pt}subO}\ \isaconst{gmsV}}%
}%
\SNIP{Hybrids-Paper-Statements:thm:gms-swkEE-0}{%
\isakeywordONE{thm}\isamarkupfalse%
\ gms{\isacharunderscore}{\kern0pt}swkEE%
\isanewline%
}%
\SNIP{Hybrids-Paper-Statements:thm:gms-swkEE-1}{%
\isa{{\isasymlbrakk}\isaconst{gms{\isacharunderscore}{\kern0pt}jElEq}\ \isavar{u}\ \isavar{{\isasymGamma}}\ \isavar{a}\ \isavar{b}\ \isavar{A}{\isacharsemicolon}{\kern0pt}\ \isaconst{gms{\isacharunderscore}{\kern0pt}jTy}\ \isavar{u}\ \isavar{{\isasymGamma}}\ \isavar{Y}{\isasymrbrakk}\ {\isasymLongrightarrow}\ \isaconst{gms{\isacharunderscore}{\kern0pt}jElEq}\ \isavar{u}\ {\isacharparenleft}{\kern0pt}\isavar{Y}\ {\isacharhash}{\kern0pt}\ \isavar{{\isasymGamma}}{\isacharparenright}{\kern0pt}\ {\isacharparenleft}{\kern0pt}\isaconst{gms{\isacharunderscore}{\kern0pt}liftO}\ \isavar{a}{\isacharparenright}{\kern0pt}\ {\isacharparenleft}{\kern0pt}\isaconst{gms{\isacharunderscore}{\kern0pt}liftO}\ \isavar{b}{\isacharparenright}{\kern0pt}\ {\isacharparenleft}{\kern0pt}\isaconst{gms{\isacharunderscore}{\kern0pt}liftT}\ \isavar{A}{\isacharparenright}{\kern0pt}}%
}%
\SNIP{Hybrids-Paper-Statements:thm:gms-swkT-0}{%
\isakeywordONE{thm}\isamarkupfalse%
\ gms{\isacharunderscore}{\kern0pt}swkT%
\isanewline%
}%
\SNIP{Hybrids-Paper-Statements:thm:gms-swkT-1}{%
\isa{{\isasymlbrakk}\isaconst{gms{\isacharunderscore}{\kern0pt}jTy}\ \isavar{u}\ \isavar{{\isasymGamma}}\ \isavar{A}{\isacharsemicolon}{\kern0pt}\ \isaconst{gms{\isacharunderscore}{\kern0pt}jTy}\ \isavar{u}\ \isavar{{\isasymGamma}}\ \isavar{Y}{\isasymrbrakk}\ {\isasymLongrightarrow}\ \isaconst{gms{\isacharunderscore}{\kern0pt}jTy}\ \isavar{u}\ {\isacharparenleft}{\kern0pt}\isavar{Y}\ {\isacharhash}{\kern0pt}\ \isavar{{\isasymGamma}}{\isacharparenright}{\kern0pt}\ {\isacharparenleft}{\kern0pt}\isaconst{gms{\isacharunderscore}{\kern0pt}liftT}\ \isavar{A}{\isacharparenright}{\kern0pt}}%
}%
\SNIP{Hybrids-Paper-Statements:thm:gms-swk-ren-0}{%
\isakeywordONE{thm}\isamarkupfalse%
\ gms{\isacharunderscore}{\kern0pt}swk{\isacharunderscore}{\kern0pt}ren%
\isanewline%
}%
\SNIP{Hybrids-Paper-Statements:thm:gms-swk-ren-1}{%
\isa{\isaconst{gms{\isacharunderscore}{\kern0pt}sderF}\ \isavar{u}\ \isavar{J}\ {\isasymLongrightarrow}\ {\isasymforall}\isabound{r}\ \isabound{{\isasymGamma}{\isacharprime}{\kern0pt}}{\isachardot}{\kern0pt}\ \isaconst{gms{\isacharunderscore}{\kern0pt}wkr}\ \isavar{u}\ \isabound{r}\ {\isacharparenleft}{\kern0pt}\isaconst{gms{\isacharunderscore}{\kern0pt}jctx}\ \isavar{J}{\isacharparenright}{\kern0pt}\ \isabound{{\isasymGamma}{\isacharprime}{\kern0pt}}\ {\isasymlongrightarrow}\ \isaconst{gms{\isacharunderscore}{\kern0pt}sderF}\ \isavar{u}\ {\isacharparenleft}{\kern0pt}\isaconst{gms{\isacharunderscore}{\kern0pt}jren}\ \isabound{r}\ \isabound{{\isasymGamma}{\isacharprime}{\kern0pt}}\ \isavar{J}{\isacharparenright}{\kern0pt}}%
}%
\SNIP{Hybrids-Paper-Statements:thm:gmsa-Jfree-iff-0}{%
\isakeywordONE{thm}\isamarkupfalse%
\ gmsa{\isacharunderscore}{\kern0pt}Jfree{\isacharunderscore}{\kern0pt}iff%
\isanewline%
}%
\SNIP{Hybrids-Paper-Statements:thm:gmsa-Jfree-iff-1}{%
\isa{\isaconst{gmsa{\isacharunderscore}{\kern0pt}dropJ}\ \isavar{J}\ {\isacharequal}{\kern0pt}\ \isavar{J}\ {\isasymLongrightarrow}\ \isaconst{gmsa{\isacharunderscore}{\kern0pt}der}\ \isavar{J}\ {\isacharequal}{\kern0pt}\ \isaconst{gmsa{\isacharunderscore}{\kern0pt}guJ}\ \isavar{J}}%
}%
\SNIP{Hybrids-Paper-Statements:thm:gmsa-drop-der-0}{%
\isakeywordONE{thm}\isamarkupfalse%
\ gmsa{\isacharunderscore}{\kern0pt}drop{\isacharunderscore}{\kern0pt}der%
\isanewline%
}%
\SNIP{Hybrids-Paper-Statements:thm:gmsa-drop-der-1}{%
\isa{\isaconst{gmsa{\isacharunderscore}{\kern0pt}derF}\ \isavar{u}\ \isavar{J}\ {\isasymLongrightarrow}\ \isaconst{gmsa{\isacharunderscore}{\kern0pt}der}\ {\isacharparenleft}{\kern0pt}\isaconst{gmsa{\isacharunderscore}{\kern0pt}dropJ}\ \isavar{J}{\isacharparenright}{\kern0pt}}%
}%
\SNIP{Hybrids-Paper-Statements:thm:gmsa-er-sder-0}{%
\isakeywordONE{thm}\isamarkupfalse%
\ gmsa{\isacharunderscore}{\kern0pt}er{\isacharunderscore}{\kern0pt}sder%
\isanewline%
}%
\SNIP{Hybrids-Paper-Statements:thm:gmsa-er-sder-1}{%
\isa{\isaconst{gmsa{\isacharunderscore}{\kern0pt}derF}\ \isavar{u}\ \isavar{J}\ {\isasymLongrightarrow}\ \isaconst{gms{\isacharunderscore}{\kern0pt}sderF}\ \isavar{u}\ {\isacharparenleft}{\kern0pt}\isaconst{gmsa{\isacharunderscore}{\kern0pt}erJ}\ \isavar{J}{\isacharparenright}{\kern0pt}}%
}%
\SNIP{Hybrids-Paper-Statements:thm:gmsa-gl-der-0}{%
\isakeywordONE{thm}\isamarkupfalse%
\ gmsa{\isacharunderscore}{\kern0pt}gl{\isacharunderscore}{\kern0pt}der%
\isanewline%
}%
\SNIP{Hybrids-Paper-Statements:thm:gmsa-gl-der-1}{%
\isa{{\isasymlbrakk}\isaconst{gmsa{\isacharunderscore}{\kern0pt}derF}\ \isavar{u}\ \isavar{J}{\isacharsemicolon}{\kern0pt}\ \isavar{u}\ {\isacharequal}{\kern0pt}\ \isaconst{False}{\isasymrbrakk}\ {\isasymLongrightarrow}\ \isaconst{gmsa{\isacharunderscore}{\kern0pt}glJ}\ \isavar{J}}%
}%
\SNIP{Hybrids-Paper-Statements:thm:gmsa-gml-smith-er-0}{%
\isakeywordONE{thm}\isamarkupfalse%
\ gmsa{\isacharunderscore}{\kern0pt}gml{\isacharunderscore}{\kern0pt}smith{\isacharunderscore}{\kern0pt}er%
\isanewline%
}%
\SNIP{Hybrids-Paper-Statements:thm:gmsa-gml-smith-er-1}{%
\isa{{\isasymlbrakk}\isaconst{gml{\isacharunderscore}{\kern0pt}der}\ \isavar{J}{\isacharsemicolon}{\kern0pt}\ \isaconst{gms{\isacharunderscore}{\kern0pt}gml{\isacharunderscore}{\kern0pt}vctx}\ {\isacharparenleft}{\kern0pt}\isaconst{gms{\isacharunderscore}{\kern0pt}gml{\isacharunderscore}{\kern0pt}ctx}\ \isavar{J}{\isacharparenright}{\kern0pt}{\isacharsemicolon}{\kern0pt}\ {\isasymforall}\isabound{{\isasymDelta}}\ \isabound{{\isasymsigma}}\ \isabound{{\isasymGamma}}{\isachardot}{\kern0pt}\ \isavar{J}\ {\isasymnoteq}\ \isaconst{JMor}\ \isabound{{\isasymDelta}}\ \isabound{{\isasymsigma}}\ \isabound{{\isasymGamma}}{\isasymrbrakk}\ {\isasymLongrightarrow}\ \isaconst{gms{\isacharunderscore}{\kern0pt}gml{\isacharunderscore}{\kern0pt}erJ}\ \isaconst{gms{\isacharunderscore}{\kern0pt}sder{\isacharunderscore}{\kern0pt}noU}\ \isavar{J}}%
}%
\SNIP{Hybrids-Paper-Statements:thm:gmsa-gu-der-0}{%
\isakeywordONE{thm}\isamarkupfalse%
\ gmsa{\isacharunderscore}{\kern0pt}gu{\isacharunderscore}{\kern0pt}der%
\isanewline%
}%
\SNIP{Hybrids-Paper-Statements:thm:gmsa-gu-der-1}{%
\isa{\isaconst{gmsa{\isacharunderscore}{\kern0pt}derF}\ \isavar{u}\ \isavar{J}\ {\isasymLongrightarrow}\ \isaconst{gmsa{\isacharunderscore}{\kern0pt}guJ}\ \isavar{J}}%
}%
\SNIP{Hybrids-Paper-Statements:thm:gmsa-phi-not-der-0}{%
\isakeywordONE{thm}\isamarkupfalse%
\ gmsa{\isacharunderscore}{\kern0pt}phi{\isacharunderscore}{\kern0pt}not{\isacharunderscore}{\kern0pt}der%
\isanewline%
}%
\SNIP{Hybrids-Paper-Statements:thm:gmsa-phi-not-der-1}{%
\isa{{\isasymlbrakk}\isaconst{gms{\isacharunderscore}{\kern0pt}phiC}\ {\isacharparenleft}{\kern0pt}\isaconst{map}\ \isaconst{gmsa{\isacharunderscore}{\kern0pt}erT}\ \isavar{{\isasymGamma}}{\isacharparenright}{\kern0pt}{\isacharsemicolon}{\kern0pt}\ {\isasymnot}\ \isaconst{gms{\isacharunderscore}{\kern0pt}phi}\ {\isacharparenleft}{\kern0pt}\isaconst{gmsa{\isacharunderscore}{\kern0pt}erT}\ \isavar{A}{\isacharparenright}{\kern0pt}{\isasymrbrakk}\ {\isasymLongrightarrow}\ {\isasymnot}\ \isaconst{gmsa{\isacharunderscore}{\kern0pt}jEl}\ \isaconst{False}\ \isavar{{\isasymGamma}}\ \isavar{c}\ \isavar{A}}%
}%
\SNIP{Hybrids-Paper-Statements:thm:gmt-axA-chainW-0}{%
\isakeywordONE{thm}\isamarkupfalse%
\ gmt{\isacharunderscore}{\kern0pt}axA{\isacharunderscore}{\kern0pt}chainW%
\isanewline%
}%
\SNIP{Hybrids-Paper-Statements:thm:gmt-axA-chainW-1}{%
\isa{\isaconst{gtg{\isacharunderscore}{\kern0pt}axA}\ \isavar{mem}\ {\isasymLongrightarrow}\ \isaconst{gmt{\isacharunderscore}{\kern0pt}chainW}\ \isavar{mem}}%
}%
\SNIP{Hybrids-Paper-Statements:thm:gmt-col-der1-0}{%
\isakeywordONE{thm}\isamarkupfalse%
\ gmt{\isacharunderscore}{\kern0pt}col{\isacharunderscore}{\kern0pt}der{\isadigit{1}}%
\isanewline%
}%
\SNIP{Hybrids-Paper-Statements:thm:gmt-col-der1-1}{%
\isa{\isaconst{gmt{\isacharunderscore}{\kern0pt}derF}\ {\isacharparenleft}{\kern0pt}\isaconst{enat}\ {\isadigit{1}}{\isacharparenright}{\kern0pt}\ \isavar{F}\ \isavar{J}\ {\isasymLongrightarrow}\ \isaconst{gml{\isacharunderscore}{\kern0pt}uderF}\ \isavar{F}\ {\isacharparenleft}{\kern0pt}\isaconst{gmt{\isacharunderscore}{\kern0pt}colJ}\ \isavar{J}{\isacharparenright}{\kern0pt}}%
}%
\SNIP{Hybrids-Paper-Statements:thm:gmt-derF-fin-support-0}{%
\isakeywordONE{thm}\isamarkupfalse%
\ gmt{\isacharunderscore}{\kern0pt}derF{\isacharunderscore}{\kern0pt}fin{\isacharunderscore}{\kern0pt}support%
\isanewline%
}%
\SNIP{Hybrids-Paper-Statements:thm:gmt-derF-fin-support-1}{%
\isa{\isaconst{gmt{\isacharunderscore}{\kern0pt}derF}\ {\isasyminfinity}\ \isavar{F}\ \isavar{J}\ {\isasymLongrightarrow}\ {\isasymexists}\isabound{N}{\isachardot}{\kern0pt}\ {\isasymforall}\isabound{M}{\isasymge}\isabound{N}{\isachardot}{\kern0pt}\ \isaconst{gmt{\isacharunderscore}{\kern0pt}derF}\ {\isacharparenleft}{\kern0pt}\isaconst{enat}\ \isabound{M}{\isacharparenright}{\kern0pt}\ \isavar{F}\ \isavar{J}}%
}%
\SNIP{Hybrids-Paper-Statements:thm:gmt-no-self-all-0}{%
\isakeywordONE{thm}\isamarkupfalse%
\ gmt{\isacharunderscore}{\kern0pt}no{\isacharunderscore}{\kern0pt}self{\isacharunderscore}{\kern0pt}all%
\isanewline%
}%
\SNIP{Hybrids-Paper-Statements:thm:gmt-no-self-all-1}{%
\isa{{\isacharparenleft}{\kern0pt}{\isasymAnd}\isabound{n}{\isachardot}{\kern0pt}\ \isaconst{gtg{\isacharunderscore}{\kern0pt}modelN}\ \isavar{mem}\ \isavar{memp}\ \isavar{mpair}\ \isavar{muni}\ \isavar{mpow}\ \isavar{mrep}\ \isavar{msep}\ \isavar{momg}\ \isavar{mch}\ \isavar{gzh}\ \isavar{gzv}\ \isabound{n}{\isacharparenright}{\kern0pt}\ {\isasymLongrightarrow}\ {\isasymnot}\ \isaconst{gmt{\isacharunderscore}{\kern0pt}der}\ {\isasyminfinity}\ {\isacharparenleft}{\kern0pt}\isaconst{gmtJEl}\ {\isacharbrackleft}{\kern0pt}{\isacharbrackright}{\kern0pt}\ {\isacharparenleft}{\kern0pt}\isaconst{gmtCU}\ \isavar{l}{\isacharparenright}{\kern0pt}\ {\isacharparenleft}{\kern0pt}\isaconst{gmtU}\ \isavar{l}{\isacharparenright}{\kern0pt}{\isacharparenright}{\kern0pt}}%
}%
\SNIP{Hybrids-Paper-Statements:thm:gmt-no-self-fin-N-0}{%
\isakeywordONE{thm}\isamarkupfalse%
\ gmt{\isacharunderscore}{\kern0pt}no{\isacharunderscore}{\kern0pt}self{\isacharunderscore}{\kern0pt}fin{\isacharunderscore}{\kern0pt}N%
\isanewline%
}%
\SNIP{Hybrids-Paper-Statements:thm:gmt-no-self-fin-N-1}{%
\isa{\isaconst{gtg{\isacharunderscore}{\kern0pt}modelN{\isacharunderscore}{\kern0pt}core}\ \isavar{mem}\ \isavar{memp}\ \isavar{mpair}\ \isavar{muni}\ \isavar{mpow}\ \isavar{mrep}\ \isavar{msep}\ \isavar{momg}\ \isavar{mch}\ \isavar{gzh}\ \isavar{gzv}\ \isavar{n}\ {\isasymLongrightarrow}\ {\isasymnot}\ \isaconst{gmt{\isacharunderscore}{\kern0pt}der{\isacharunderscore}{\kern0pt}fin}\ {\isacharparenleft}{\kern0pt}\isaconst{enat}\ \isavar{n}{\isacharparenright}{\kern0pt}\ {\isacharparenleft}{\kern0pt}\isaconst{gmtJEl}\ {\isacharbrackleft}{\kern0pt}{\isacharbrackright}{\kern0pt}\ {\isacharparenleft}{\kern0pt}\isaconst{gmtCU}\ \isavar{l}{\isacharparenright}{\kern0pt}\ {\isacharparenleft}{\kern0pt}\isaconst{gmtU}\ \isavar{l}{\isacharparenright}{\kern0pt}{\isacharparenright}{\kern0pt}}%
}%
\SNIP{Hybrids-Paper-Statements:thm:gpg-ctl-full-el-nonpos-0}{%
\isakeywordONE{thm}\isamarkupfalse%
\ gpg{\isacharunderscore}{\kern0pt}ctl{\isacharunderscore}{\kern0pt}full{\isacharunderscore}{\kern0pt}el{\isacharunderscore}{\kern0pt}nonpos%
\isanewline%
}%
\SNIP{Hybrids-Paper-Statements:thm:gpg-ctl-full-el-nonpos-1}{%
\isa{\isaconst{gml{\isacharunderscore}{\kern0pt}der}\ {\isacharparenleft}{\kern0pt}\isaconst{JEl}\ {\isacharbrackleft}{\kern0pt}{\isacharbrackright}{\kern0pt}\ \isaconst{gma{\isacharunderscore}{\kern0pt}ex{\isacharunderscore}{\kern0pt}A{\isadigit{0}}}\ \isaconst{gpg{\isacharunderscore}{\kern0pt}ctl{\isacharunderscore}{\kern0pt}PiF}{\isacharparenright}{\kern0pt}}%
}%
\SNIP{Hybrids-Paper-Statements:thm:gpg-ctl-vctx-fun-0}{%
\isakeywordONE{thm}\isamarkupfalse%
\ gpg{\isacharunderscore}{\kern0pt}ctl{\isacharunderscore}{\kern0pt}vctx{\isacharunderscore}{\kern0pt}fun%
\isanewline%
}%
\SNIP{Hybrids-Paper-Statements:thm:gpg-ctl-vctx-fun-1}{%
\isa{\isaconst{gmk{\isacharunderscore}{\kern0pt}vctx}\ {\isacharbrackleft}{\kern0pt}\isaconst{gpg{\isacharunderscore}{\kern0pt}ctl{\isacharunderscore}{\kern0pt}PiNN}{\isacharbrackright}{\kern0pt}}%
}%
\SNIP{Hybrids-Paper-Statements:thm:gtg-cl-free-0}{%
\isakeywordONE{thm}\isamarkupfalse%
\ gtg{\isacharunderscore}{\kern0pt}cl{\isacharunderscore}{\kern0pt}free%
\isanewline%
}%
\SNIP{Hybrids-Paper-Statements:thm:gtg-cl-free-1}{%
\isa{\isaconst{gtg{\isacharunderscore}{\kern0pt}cl}\ \isavar{W}\ \isavar{Ax}\ {\isasymLongrightarrow}\ \isaconst{free}\ \isavar{i}\ {\isacharparenleft}{\kern0pt}\isavar{Ax}\ {\isacharbar}{\kern0pt}{\isasymunion}{\isacharbar}{\kern0pt}\ \isavar{{\isasymGamma}}{\isacharparenright}{\kern0pt}\ {\isacharequal}{\kern0pt}\ \isaconst{free}\ \isavar{i}\ \isavar{{\isasymGamma}}}%
}%
\SNIP{Hybrids-Paper-Statements:thm:gtg-cl-ins-0}{%
\isakeywordONE{thm}\isamarkupfalse%
\ gtg{\isacharunderscore}{\kern0pt}cl{\isacharunderscore}{\kern0pt}ins%
\isanewline%
}%
\SNIP{Hybrids-Paper-Statements:thm:gtg-cl-ins-1}{%
\isa{\isavar{Ax}\ {\isacharbar}{\kern0pt}{\isasymunion}{\isacharbar}{\kern0pt}\ {\isacharparenleft}{\kern0pt}\isavar{a}\ {\isasymtriangleright}\ \isavar{{\isasymGamma}}{\isacharparenright}{\kern0pt}\ {\isacharequal}{\kern0pt}\ \isavar{a}\ {\isasymtriangleright}\ \isavar{Ax}\ {\isacharbar}{\kern0pt}{\isasymunion}{\isacharbar}{\kern0pt}\ \isavar{{\isasymGamma}}}%
}%
\SNIP{Hybrids-Paper-Statements:thm:gtg-cl-lift-0}{%
\isakeywordONE{thm}\isamarkupfalse%
\ gtg{\isacharunderscore}{\kern0pt}cl{\isacharunderscore}{\kern0pt}lift%
\isanewline%
}%
\SNIP{Hybrids-Paper-Statements:thm:gtg-cl-lift-1}{%
\isa{\isaconst{gtg{\isacharunderscore}{\kern0pt}cl}\ \isavar{W}\ \isavar{Ax}\ {\isasymLongrightarrow}\ \isaconst{lift}\ \isavar{v}\ \isavar{n}\ {\isacharparenleft}{\kern0pt}\isavar{Ax}\ {\isacharbar}{\kern0pt}{\isasymunion}{\isacharbar}{\kern0pt}\ \isavar{{\isasymGamma}}{\isacharparenright}{\kern0pt}\ {\isacharequal}{\kern0pt}\ \isavar{Ax}\ {\isacharbar}{\kern0pt}{\isasymunion}{\isacharbar}{\kern0pt}\ \isaconst{lift}\ \isavar{v}\ \isavar{n}\ \isavar{{\isasymGamma}}}%
}%
\SNIP{Hybrids-Paper-Statements:thm:gtg-cl-sub1-0}{%
\isakeywordONE{thm}\isamarkupfalse%
\ gtg{\isacharunderscore}{\kern0pt}cl{\isacharunderscore}{\kern0pt}sub{\isadigit{1}}%
\isanewline%
}%
\SNIP{Hybrids-Paper-Statements:thm:gtg-cl-sub1-1}{%
\isa{\isaconst{gtg{\isacharunderscore}{\kern0pt}cl}\ \isavar{W}\ \isavar{Ax}\ {\isasymLongrightarrow}\ {\isacharbrackleft}{\kern0pt}\isavar{v}{\isasymZpinj}\isavar{s}{\isacharbrackright}{\kern0pt}{\isacharparenleft}{\kern0pt}\isavar{Ax}\ {\isacharbar}{\kern0pt}{\isasymunion}{\isacharbar}{\kern0pt}\ \isavar{{\isasymGamma}}{\isacharparenright}{\kern0pt}\ {\isacharequal}{\kern0pt}\ \isavar{Ax}\ {\isacharbar}{\kern0pt}{\isasymunion}{\isacharbar}{\kern0pt}\ {\isacharbrackleft}{\kern0pt}\isavar{v}{\isasymZpinj}\isavar{s}{\isacharbrackright}{\kern0pt}\isavar{{\isasymGamma}}}%
}%
\SNIP{Hybrids-Paper-Statements:thm:gtg-modelA-N-0}{%
\isakeywordONE{thm}\isamarkupfalse%
\ gtg{\isacharunderscore}{\kern0pt}modelA{\isacharunderscore}{\kern0pt}N%
\isanewline%
}%
\SNIP{Hybrids-Paper-Statements:thm:gtg-modelA-N-1}{%
\isa{\isaconst{gtg{\isacharunderscore}{\kern0pt}modelA}\ \isavar{mem}\ \isavar{memp}\ \isavar{mpair}\ \isavar{muni}\ \isavar{mpow}\ \isavar{mrep}\ \isavar{msep}\ \isavar{momg}\ \isavar{mch}\ \isavar{gzh}\ \isavar{gzv}\ {\isasymLongrightarrow}\ \isaconst{gtg{\isacharunderscore}{\kern0pt}modelN}\ \isavar{mem}\ \isavar{memp}\ \isavar{mpair}\ \isavar{muni}\ \isavar{mpow}\ \isavar{mrep}\ \isavar{msep}\ \isavar{momg}\ \isavar{mch}\ \isavar{gzh}\ \isavar{gzv}\ \isavar{n}}%
}%
\SNIP{Hybrids-Paper-Statements:thm:gtg-modelN-0-0}{%
\isakeywordONE{thm}\isamarkupfalse%
\ gtg{\isacharunderscore}{\kern0pt}modelN{\isacharunderscore}{\kern0pt}{\isadigit{0}}%
\isanewline%
}%
\SNIP{Hybrids-Paper-Statements:thm:gtg-modelN-0-1}{%
\isa{\isaconst{gz{\isacharunderscore}{\kern0pt}fpmodel}\ \isavar{mem}\ \isavar{memp}\ \isavar{mpair}\ \isavar{muni}\ \isavar{mpow}\ \isavar{mrep}\ \isavar{msep}\ \isavar{momg}\ \isavar{mch}\ \isavar{gzh}\ \isavar{gzv}\ {\isasymLongrightarrow}\ \isaconst{gtg{\isacharunderscore}{\kern0pt}modelN}\ \isavar{mem}\ \isavar{memp}\ \isavar{mpair}\ \isavar{muni}\ \isavar{mpow}\ \isavar{mrep}\ \isavar{msep}\ \isavar{momg}\ \isavar{mch}\ \isavar{gzh}\ \isavar{gzv}\ {\isadigit{0}}}%
}%
\SNIP{Hybrids-Paper-Statements:thm:gtm-CR-sym-0}{%
\isakeywordONE{thm}\isamarkupfalse%
\ gtm{\isacharunderscore}{\kern0pt}CR{\isacharunderscore}{\kern0pt}sym%
\isanewline%
}%
\SNIP{Hybrids-Paper-Statements:thm:gtm-CR-sym-1}{%
\isa{\isaconst{gtm{\isacharunderscore}{\kern0pt}CR}\ \isavar{{\isasymDelta}}\ \isavar{{\isasymrho}}\ \isavar{{\isasymrho}{\isacharprime}{\kern0pt}}\ {\isasymLongrightarrow}\ \isaconst{gtm{\isacharunderscore}{\kern0pt}CR}\ \isavar{{\isasymDelta}}\ \isavar{{\isasymrho}{\isacharprime}{\kern0pt}}\ \isavar{{\isasymrho}}}%
}%
\SNIP{Hybrids-Paper-Statements:thm:gtm-CR-trans-0}{%
\isakeywordONE{thm}\isamarkupfalse%
\ gtm{\isacharunderscore}{\kern0pt}CR{\isacharunderscore}{\kern0pt}trans%
\isanewline%
}%
\SNIP{Hybrids-Paper-Statements:thm:gtm-CR-trans-1}{%
\isa{{\isasymlbrakk}\isaconst{gtm{\isacharunderscore}{\kern0pt}CR}\ \isavar{{\isasymDelta}}\ \isavar{{\isasymrho}}\ \isavar{{\isasymrho}{\isacharprime}{\kern0pt}}{\isacharsemicolon}{\kern0pt}\ \isaconst{gtm{\isacharunderscore}{\kern0pt}CR}\ \isavar{{\isasymDelta}}\ \isavar{{\isasymrho}{\isacharprime}{\kern0pt}}\ \isavar{{\isasymrho}{\isacharprime}{\kern0pt}{\isacharprime}{\kern0pt}}{\isasymrbrakk}\ {\isasymLongrightarrow}\ \isaconst{gtm{\isacharunderscore}{\kern0pt}CR}\ \isavar{{\isasymDelta}}\ \isavar{{\isasymrho}}\ \isavar{{\isasymrho}{\isacharprime}{\kern0pt}{\isacharprime}{\kern0pt}}}%
}%
\SNIP{Hybrids-Paper-Statements:thm:gtm-EL-sub-0}{%
\isakeywordONE{thm}\isamarkupfalse%
\ gtm{\isacharunderscore}{\kern0pt}EL{\isacharunderscore}{\kern0pt}sub%
\isanewline%
}%
\SNIP{Hybrids-Paper-Statements:thm:gtm-EL-sub-1}{%
\isa{\isaconst{gtm{\isacharunderscore}{\kern0pt}EL}\ {\isacharparenleft}{\kern0pt}\isaconst{gms{\isacharunderscore}{\kern0pt}subT}\ \isavar{{\isasymsigma}}\ \isavar{A}{\isacharparenright}{\kern0pt}\ \isavar{{\isasymrho}}\ {\isacharequal}{\kern0pt}\ \isaconst{gtm{\isacharunderscore}{\kern0pt}EL}\ \isavar{A}\ {\isacharparenleft}{\kern0pt}\isaconst{gtm{\isacharunderscore}{\kern0pt}cmp}\ \isavar{{\isasymrho}}\ \isavar{{\isasymsigma}}{\isacharparenright}{\kern0pt}}%
}%
\SNIP{Hybrids-Paper-Statements:thm:gtm-L-all-0}{%
\isakeywordONE{thm}\isamarkupfalse%
\ gtm{\isacharunderscore}{\kern0pt}L{\isacharunderscore}{\kern0pt}all%
\isanewline%
}%
\SNIP{Hybrids-Paper-Statements:thm:gtm-L-all-1}{%
\isa{\isaconst{gms{\isacharunderscore}{\kern0pt}xall}\ \isaconst{gtm{\isacharunderscore}{\kern0pt}jC}\ \isaconst{gtm{\isacharunderscore}{\kern0pt}jT}\ \isaconst{gtm{\isacharunderscore}{\kern0pt}jTE}\ \isaconst{gtm{\isacharunderscore}{\kern0pt}jE}\ \isaconst{gtm{\isacharunderscore}{\kern0pt}jEE}\ {\isacharparenleft}{\kern0pt}{\isacharhash}{\kern0pt}{\isacharparenright}{\kern0pt}\ {\isacharbrackleft}{\kern0pt}{\isacharbrackright}{\kern0pt}\ \isaconst{gms{\isacharunderscore}{\kern0pt}subT}\ \isaconst{gms{\isacharunderscore}{\kern0pt}subO}\ \isaconst{gmsV}\ \isaconst{gml{\isacharunderscore}{\kern0pt}subT}\ \isaconst{gml{\isacharunderscore}{\kern0pt}subO}\ \isaconst{gmlV}\ \isaconst{gml{\isacharunderscore}{\kern0pt}liftT}\ \isaconst{gml{\isacharunderscore}{\kern0pt}liftO}\ \isaconst{gml{\isacharunderscore}{\kern0pt}instT}\ \isaconst{gml{\isacharunderscore}{\kern0pt}instO}\ \isaconst{gml{\isacharunderscore}{\kern0pt}inst{\isadigit{2}}O}\ \isaconst{gms{\isacharunderscore}{\kern0pt}erT}\ \isaconst{gms{\isacharunderscore}{\kern0pt}erO}\ \isaconst{gmlPi}\ \isaconst{gmlLam}\ \isaconst{gmlApp}\ \isaconst{gmsPi}\ \isaconst{gmsLam}\ \isaconst{gmsApp}\ \isaconst{gmlSig}\ \isaconst{gmlPair}\ \isaconst{gmlSpl}\ \isaconst{gml{\isacharunderscore}{\kern0pt}mPair}\ \isaconst{gmsSig}\ \isaconst{gmsPair}\ \isaconst{gmsE}\ \isaconst{gmlPlus}\ \isaconst{gmlInl}\ \isaconst{gmlInr}\ \isaconst{gmlCase}\ \isaconst{gml{\isacharunderscore}{\kern0pt}mInl}\ \isaconst{gml{\isacharunderscore}{\kern0pt}mInr}\ \isaconst{gmsPlus}\ \isaconst{gmsInl}\ \isaconst{gmsInr}\ \isaconst{gmsD}\ \isaconst{gmlId}\ \isaconst{gmlRefl}\ \isaconst{gmsId}\ \isaconst{gmsRefl}\ \isaconst{gmlFin}\ \isaconst{gmlFinEl}\ \isaconst{gmlFinRec}\ \isaconst{gmsFin}\ \isaconst{gmsFinEl}\ \isaconst{gmsFinRec}\ \isaconst{gmlNat}\ \isaconst{gmlZero}\ \isaconst{gmlSuc}\ \isaconst{gmlRec}\ \isaconst{gml{\isacharunderscore}{\kern0pt}mSuc}\ \isaconst{gmsNat}\ \isaconst{gmsZero}\ \isaconst{gmsSuc}\ \isaconst{gmsRec}}%
}%
\SNIP{Hybrids-Paper-Statements:thm:gtm-L-pi-0}{%
\isakeywordONE{thm}\isamarkupfalse%
\ gtm{\isacharunderscore}{\kern0pt}L{\isacharunderscore}{\kern0pt}pi%
\isanewline%
}%
\SNIP{Hybrids-Paper-Statements:thm:gtm-L-pi-1}{%
\isa{\isaconst{gms{\isacharunderscore}{\kern0pt}xpi}\ \isaconst{gtm{\isacharunderscore}{\kern0pt}jC}\ \isaconst{gtm{\isacharunderscore}{\kern0pt}jT}\ \isaconst{gtm{\isacharunderscore}{\kern0pt}jTE}\ \isaconst{gtm{\isacharunderscore}{\kern0pt}jE}\ \isaconst{gtm{\isacharunderscore}{\kern0pt}jEE}\ {\isacharparenleft}{\kern0pt}{\isacharhash}{\kern0pt}{\isacharparenright}{\kern0pt}\ {\isacharbrackleft}{\kern0pt}{\isacharbrackright}{\kern0pt}\ \isaconst{gms{\isacharunderscore}{\kern0pt}subT}\ \isaconst{gms{\isacharunderscore}{\kern0pt}subO}\ \isaconst{gmsV}\ \isaconst{gml{\isacharunderscore}{\kern0pt}subT}\ \isaconst{gml{\isacharunderscore}{\kern0pt}subO}\ \isaconst{gmlV}\ \isaconst{gml{\isacharunderscore}{\kern0pt}liftT}\ \isaconst{gml{\isacharunderscore}{\kern0pt}liftO}\ \isaconst{gml{\isacharunderscore}{\kern0pt}instT}\ \isaconst{gml{\isacharunderscore}{\kern0pt}instO}\ \isaconst{gml{\isacharunderscore}{\kern0pt}inst{\isadigit{2}}O}\ \isaconst{gms{\isacharunderscore}{\kern0pt}erT}\ \isaconst{gms{\isacharunderscore}{\kern0pt}erO}\ \isaconst{gmlPi}\ \isaconst{gmlLam}\ \isaconst{gmlApp}\ \isaconst{gmsPi}\ \isaconst{gmsLam}\ \isaconst{gmsApp}}%
}%
\SNIP{Hybrids-Paper-Statements:thm:gtm-L-psig-0}{%
\isakeywordONE{thm}\isamarkupfalse%
\ gtm{\isacharunderscore}{\kern0pt}L{\isacharunderscore}{\kern0pt}psig%
\isanewline%
}%
\SNIP{Hybrids-Paper-Statements:thm:gtm-L-psig-1}{%
\isa{\isaconst{gms{\isacharunderscore}{\kern0pt}psig}\ \isaconst{gtm{\isacharunderscore}{\kern0pt}jC}\ \isaconst{gtm{\isacharunderscore}{\kern0pt}jT}\ \isaconst{gtm{\isacharunderscore}{\kern0pt}jTE}\ \isaconst{gtm{\isacharunderscore}{\kern0pt}jE}\ \isaconst{gtm{\isacharunderscore}{\kern0pt}jEE}\ {\isacharparenleft}{\kern0pt}{\isacharhash}{\kern0pt}{\isacharparenright}{\kern0pt}\ {\isacharbrackleft}{\kern0pt}{\isacharbrackright}{\kern0pt}\ \isaconst{gms{\isacharunderscore}{\kern0pt}subT}\ \isaconst{gms{\isacharunderscore}{\kern0pt}subO}\ \isaconst{gmsV}\ \isaconst{gml{\isacharunderscore}{\kern0pt}subT}\ \isaconst{gml{\isacharunderscore}{\kern0pt}subO}\ \isaconst{gmlV}\ \isaconst{gml{\isacharunderscore}{\kern0pt}liftT}\ \isaconst{gml{\isacharunderscore}{\kern0pt}liftO}\ \isaconst{gml{\isacharunderscore}{\kern0pt}instT}\ \isaconst{gml{\isacharunderscore}{\kern0pt}instO}\ \isaconst{gml{\isacharunderscore}{\kern0pt}inst{\isadigit{2}}O}\ \isaconst{gms{\isacharunderscore}{\kern0pt}erT}\ \isaconst{gms{\isacharunderscore}{\kern0pt}erO}}%
}%
\SNIP{Hybrids-Paper-Statements:thm:gtm-PER-Fin-0}{%
\isakeywordONE{thm}\isamarkupfalse%
\ gtm{\isacharunderscore}{\kern0pt}PER{\isacharunderscore}{\kern0pt}Fin%
\isanewline%
}%
\SNIP{Hybrids-Paper-Statements:thm:gtm-PER-Fin-1}{%
\isa{\isaconst{gtm{\isacharunderscore}{\kern0pt}PER}\ {\isacharparenleft}{\kern0pt}\isaconst{gmsFin}\ \isavar{n}{\isacharparenright}{\kern0pt}}%
}%
\SNIP{Hybrids-Paper-Statements:thm:gtm-PER-I-0}{%
\isakeywordONE{thm}\isamarkupfalse%
\ gtm{\isacharunderscore}{\kern0pt}PER{\isacharunderscore}{\kern0pt}I%
\isanewline%
}%
\SNIP{Hybrids-Paper-Statements:thm:gtm-PER-I-1}{%
\isa{{\isasymlbrakk}{\isasymAnd}\isabound{{\isasymrho}}\ \isabound{A{\isacharprime}{\kern0pt}}\ \isabound{{\isasymrho}{\isacharprime}{\kern0pt}}{\isachardot}{\kern0pt}\ \isaconst{gtm{\isacharunderscore}{\kern0pt}TyR}\ \isavar{A}\ \isabound{{\isasymrho}}\ \isabound{A{\isacharprime}{\kern0pt}}\ \isabound{{\isasymrho}{\isacharprime}{\kern0pt}}\ {\isasymLongrightarrow}\ \isaconst{gtm{\isacharunderscore}{\kern0pt}TyR}\ \isabound{A{\isacharprime}{\kern0pt}}\ \isabound{{\isasymrho}{\isacharprime}{\kern0pt}}\ \isavar{A}\ \isabound{{\isasymrho}}{\isacharsemicolon}{\kern0pt}\ {\isasymAnd}\isabound{{\isasymrho}}\ \isabound{A{\isacharprime}{\kern0pt}}\ \isabound{{\isasymrho}{\isacharprime}{\kern0pt}}\ \isabound{A{\isacharprime}{\kern0pt}{\isacharprime}{\kern0pt}}\ \isabound{{\isasymrho}{\isacharprime}{\kern0pt}{\isacharprime}{\kern0pt}}{\isachardot}{\kern0pt}\ {\isasymlbrakk}\isaconst{gtm{\isacharunderscore}{\kern0pt}TyR}\ \isavar{A}\ \isabound{{\isasymrho}}\ \isabound{A{\isacharprime}{\kern0pt}}\ \isabound{{\isasymrho}{\isacharprime}{\kern0pt}}{\isacharsemicolon}{\kern0pt}\ \isaconst{gtm{\isacharunderscore}{\kern0pt}TyR}\ \isabound{A{\isacharprime}{\kern0pt}}\ \isabound{{\isasymrho}{\isacharprime}{\kern0pt}}\ \isabound{A{\isacharprime}{\kern0pt}{\isacharprime}{\kern0pt}}\ \isabound{{\isasymrho}{\isacharprime}{\kern0pt}{\isacharprime}{\kern0pt}}{\isasymrbrakk}\ {\isasymLongrightarrow}\ \isaconst{gtm{\isacharunderscore}{\kern0pt}TyR}\ \isavar{A}\ \isabound{{\isasymrho}}\ \isabound{A{\isacharprime}{\kern0pt}{\isacharprime}{\kern0pt}}\ \isabound{{\isasymrho}{\isacharprime}{\kern0pt}{\isacharprime}{\kern0pt}}{\isacharsemicolon}{\kern0pt}\ {\isasymAnd}\isabound{{\isasymrho}}\ \isabound{A{\isacharprime}{\kern0pt}}\ \isabound{{\isasymrho}{\isacharprime}{\kern0pt}}\ \isabound{x}\ \isabound{y}{\isachardot}{\kern0pt}\ {\isasymlbrakk}\isaconst{gtm{\isacharunderscore}{\kern0pt}TyR}\ \isavar{A}\ \isabound{{\isasymrho}}\ \isabound{A{\isacharprime}{\kern0pt}}\ \isabound{{\isasymrho}{\isacharprime}{\kern0pt}}{\isacharsemicolon}{\kern0pt}\ \isaconst{gtm{\isacharunderscore}{\kern0pt}TyR}\ \isavar{A}\ \isabound{{\isasymrho}}\ \isavar{A}\ \isabound{{\isasymrho}}{\isasymrbrakk}\ {\isasymLongrightarrow}\ \isaconst{gtm{\isacharunderscore}{\kern0pt}EL}\ \isavar{A}\ \isabound{{\isasymrho}}\ \isabound{x}\ \isabound{y}\ {\isacharequal}{\kern0pt}\ \isaconst{gtm{\isacharunderscore}{\kern0pt}EL}\ \isabound{A{\isacharprime}{\kern0pt}}\ \isabound{{\isasymrho}{\isacharprime}{\kern0pt}}\ \isabound{x}\ \isabound{y}{\isacharsemicolon}{\kern0pt}\ {\isasymAnd}\isabound{{\isasymrho}}\ \isabound{x}\ \isabound{y}{\isachardot}{\kern0pt}\ {\isasymlbrakk}\isaconst{gtm{\isacharunderscore}{\kern0pt}TyR}\ \isavar{A}\ \isabound{{\isasymrho}}\ \isavar{A}\ \isabound{{\isasymrho}}{\isacharsemicolon}{\kern0pt}\ \isaconst{gtm{\isacharunderscore}{\kern0pt}EL}\ \isavar{A}\ \isabound{{\isasymrho}}\ \isabound{x}\ \isabound{y}{\isasymrbrakk}\ {\isasymLongrightarrow}\ \isaconst{gtm{\isacharunderscore}{\kern0pt}EL}\ \isavar{A}\ \isabound{{\isasymrho}}\ \isabound{y}\ \isabound{x}{\isacharsemicolon}{\kern0pt}\ {\isasymAnd}\isabound{{\isasymrho}}\ \isabound{x}\ \isabound{y}\ \isabound{z}{\isachardot}{\kern0pt}\ {\isasymlbrakk}\isaconst{gtm{\isacharunderscore}{\kern0pt}TyR}\ \isavar{A}\ \isabound{{\isasymrho}}\ \isavar{A}\ \isabound{{\isasymrho}}{\isacharsemicolon}{\kern0pt}\ \isaconst{gtm{\isacharunderscore}{\kern0pt}EL}\ \isavar{A}\ \isabound{{\isasymrho}}\ \isabound{x}\ \isabound{y}{\isacharsemicolon}{\kern0pt}\ \isaconst{gtm{\isacharunderscore}{\kern0pt}EL}\ \isavar{A}\ \isabound{{\isasymrho}}\ \isabound{y}\ \isabound{z}{\isasymrbrakk}\ {\isasymLongrightarrow}\ \isaconst{gtm{\isacharunderscore}{\kern0pt}EL}\ \isavar{A}\ \isabound{{\isasymrho}}\ \isabound{x}\ \isabound{z}{\isacharsemicolon}{\kern0pt}\ {\isasymAnd}\isabound{{\isasymrho}}\ \isabound{x}\ \isabound{y}\ \isabound{d}{\isachardot}{\kern0pt}\ {\isasymlbrakk}\isaconst{gtm{\isacharunderscore}{\kern0pt}TyR}\ \isavar{A}\ \isabound{{\isasymrho}}\ \isavar{A}\ \isabound{{\isasymrho}}{\isacharsemicolon}{\kern0pt}\ \isaconst{gtm{\isacharunderscore}{\kern0pt}EL}\ \isavar{A}\ \isabound{{\isasymrho}}\ \isabound{x}\ \isabound{y}{\isacharsemicolon}{\kern0pt}\ \isaconst{gtm{\isacharunderscore}{\kern0pt}red}\ \isabound{d}\ \isabound{x}{\isasymrbrakk}\ {\isasymLongrightarrow}\ \isaconst{gtm{\isacharunderscore}{\kern0pt}EL}\ \isavar{A}\ \isabound{{\isasymrho}}\ \isabound{d}\ \isabound{y}{\isasymrbrakk}\ {\isasymLongrightarrow}\ \isaconst{gtm{\isacharunderscore}{\kern0pt}PER}\ \isavar{A}}%
}%
\SNIP{Hybrids-Paper-Statements:thm:gtm-PER-Id-0}{%
\isakeywordONE{thm}\isamarkupfalse%
\ gtm{\isacharunderscore}{\kern0pt}PER{\isacharunderscore}{\kern0pt}Id%
\isanewline%
}%
\SNIP{Hybrids-Paper-Statements:thm:gtm-PER-Id-1}{%
\isa{\isaconst{gtm{\isacharunderscore}{\kern0pt}PER}\ \isavar{A}\ {\isasymLongrightarrow}\ \isaconst{gtm{\isacharunderscore}{\kern0pt}PER}\ {\isacharparenleft}{\kern0pt}\isaconst{gmsId}\ \isavar{A}\ \isavar{a}\ \isavar{b}{\isacharparenright}{\kern0pt}}%
}%
\SNIP{Hybrids-Paper-Statements:thm:gtm-PER-Nat-0}{%
\isakeywordONE{thm}\isamarkupfalse%
\ gtm{\isacharunderscore}{\kern0pt}PER{\isacharunderscore}{\kern0pt}Nat%
\isanewline%
}%
\SNIP{Hybrids-Paper-Statements:thm:gtm-PER-Nat-1}{%
\isa{\isaconst{gtm{\isacharunderscore}{\kern0pt}PER}\ \isaconst{gmsNat}}%
}%
\SNIP{Hybrids-Paper-Statements:thm:gtm-PER-Pi-0}{%
\isakeywordONE{thm}\isamarkupfalse%
\ gtm{\isacharunderscore}{\kern0pt}PER{\isacharunderscore}{\kern0pt}Pi%
\isanewline%
}%
\SNIP{Hybrids-Paper-Statements:thm:gtm-PER-Pi-1}{%
\isa{{\isasymlbrakk}\isaconst{gtm{\isacharunderscore}{\kern0pt}PER}\ \isavar{A}{\isacharsemicolon}{\kern0pt}\ \isaconst{gtm{\isacharunderscore}{\kern0pt}PER}\ \isavar{B}{\isasymrbrakk}\ {\isasymLongrightarrow}\ \isaconst{gtm{\isacharunderscore}{\kern0pt}PER}\ {\isacharparenleft}{\kern0pt}\isaconst{gmsPi}\ \isavar{A}\ \isavar{B}{\isacharparenright}{\kern0pt}}%
}%
\SNIP{Hybrids-Paper-Statements:thm:gtm-PER-Plus-0}{%
\isakeywordONE{thm}\isamarkupfalse%
\ gtm{\isacharunderscore}{\kern0pt}PER{\isacharunderscore}{\kern0pt}Plus%
\isanewline%
}%
\SNIP{Hybrids-Paper-Statements:thm:gtm-PER-Plus-1}{%
\isa{{\isasymlbrakk}\isaconst{gtm{\isacharunderscore}{\kern0pt}PER}\ \isavar{A}{\isacharsemicolon}{\kern0pt}\ \isaconst{gtm{\isacharunderscore}{\kern0pt}PER}\ \isavar{B}{\isasymrbrakk}\ {\isasymLongrightarrow}\ \isaconst{gtm{\isacharunderscore}{\kern0pt}PER}\ {\isacharparenleft}{\kern0pt}\isaconst{gmsPlus}\ \isavar{A}\ \isavar{B}{\isacharparenright}{\kern0pt}}%
}%
\SNIP{Hybrids-Paper-Statements:thm:gtm-PER-Sig-0}{%
\isakeywordONE{thm}\isamarkupfalse%
\ gtm{\isacharunderscore}{\kern0pt}PER{\isacharunderscore}{\kern0pt}Sig%
\isanewline%
}%
\SNIP{Hybrids-Paper-Statements:thm:gtm-PER-Sig-1}{%
\isa{{\isasymlbrakk}\isaconst{gtm{\isacharunderscore}{\kern0pt}PER}\ \isavar{A}{\isacharsemicolon}{\kern0pt}\ \isaconst{gtm{\isacharunderscore}{\kern0pt}PER}\ \isavar{B}{\isasymrbrakk}\ {\isasymLongrightarrow}\ \isaconst{gtm{\isacharunderscore}{\kern0pt}PER}\ {\isacharparenleft}{\kern0pt}\isaconst{gmsSig}\ \isavar{A}\ \isavar{B}{\isacharparenright}{\kern0pt}}%
}%
\SNIP{Hybrids-Paper-Statements:thm:gtm-TyR-subL-0}{%
\isakeywordONE{thm}\isamarkupfalse%
\ gtm{\isacharunderscore}{\kern0pt}TyR{\isacharunderscore}{\kern0pt}subL%
\isanewline%
}%
\SNIP{Hybrids-Paper-Statements:thm:gtm-TyR-subL-1}{%
\isa{\isaconst{gtm{\isacharunderscore}{\kern0pt}TyR}\ {\isacharparenleft}{\kern0pt}\isaconst{gms{\isacharunderscore}{\kern0pt}subT}\ \isavar{{\isasymsigma}}\ \isavar{X}{\isacharparenright}{\kern0pt}\ \isavar{{\isasymrho}}\ \isavar{Y}\ \isavar{{\isasymrho}{\isacharprime}{\kern0pt}}\ {\isacharequal}{\kern0pt}\ \isaconst{gtm{\isacharunderscore}{\kern0pt}TyR}\ \isavar{X}\ {\isacharparenleft}{\kern0pt}\isaconst{gtm{\isacharunderscore}{\kern0pt}cmp}\ \isavar{{\isasymrho}}\ \isavar{{\isasymsigma}}{\isacharparenright}{\kern0pt}\ \isavar{Y}\ \isavar{{\isasymrho}{\isacharprime}{\kern0pt}}}%
}%
\SNIP{Hybrids-Paper-Statements:thm:gtm-TyR-subR-0}{%
\isakeywordONE{thm}\isamarkupfalse%
\ gtm{\isacharunderscore}{\kern0pt}TyR{\isacharunderscore}{\kern0pt}subR%
\isanewline%
}%
\SNIP{Hybrids-Paper-Statements:thm:gtm-TyR-subR-1}{%
\isa{\isaconst{gtm{\isacharunderscore}{\kern0pt}TyR}\ \isavar{X}\ \isavar{{\isasymrho}}\ {\isacharparenleft}{\kern0pt}\isaconst{gms{\isacharunderscore}{\kern0pt}subT}\ \isavar{{\isasymsigma}}\ \isavar{Y}{\isacharparenright}{\kern0pt}\ \isavar{{\isasymrho}{\isacharprime}{\kern0pt}}\ {\isacharequal}{\kern0pt}\ \isaconst{gtm{\isacharunderscore}{\kern0pt}TyR}\ \isavar{X}\ \isavar{{\isasymrho}}\ \isavar{Y}\ {\isacharparenleft}{\kern0pt}\isaconst{gtm{\isacharunderscore}{\kern0pt}cmp}\ \isavar{{\isasymrho}{\isacharprime}{\kern0pt}}\ \isavar{{\isasymsigma}}{\isacharparenright}{\kern0pt}}%
}%
\SNIP{Hybrids-Paper-Statements:thm:gtm-closed-El-0}{%
\isakeywordONE{thm}\isamarkupfalse%
\ gtm{\isacharunderscore}{\kern0pt}closed{\isacharunderscore}{\kern0pt}El%
\isanewline%
}%
\SNIP{Hybrids-Paper-Statements:thm:gtm-closed-El-1}{%
\isa{\isaconst{gml{\isacharunderscore}{\kern0pt}derF}\ \isavar{n}\ {\isacharparenleft}{\kern0pt}\isaconst{JEl}\ {\isacharbrackleft}{\kern0pt}{\isacharbrackright}{\kern0pt}\ \isavar{a}\ \isavar{A}{\isacharparenright}{\kern0pt}\ {\isasymLongrightarrow}\ \isaconst{gtm{\isacharunderscore}{\kern0pt}EL}\ {\isacharparenleft}{\kern0pt}\isaconst{gms{\isacharunderscore}{\kern0pt}erT}\ \isavar{A}{\isacharparenright}{\kern0pt}\ \isaconst{gmsV}\ {\isacharparenleft}{\kern0pt}\isaconst{gms{\isacharunderscore}{\kern0pt}erO}\ \isavar{a}{\isacharparenright}{\kern0pt}\ {\isacharparenleft}{\kern0pt}\isaconst{gms{\isacharunderscore}{\kern0pt}erO}\ \isavar{a}{\isacharparenright}{\kern0pt}}%
}%
\SNIP{Hybrids-Paper-Statements:thm:gtm-closed-ElEq-0}{%
\isakeywordONE{thm}\isamarkupfalse%
\ gtm{\isacharunderscore}{\kern0pt}closed{\isacharunderscore}{\kern0pt}ElEq%
\isanewline%
}%
\SNIP{Hybrids-Paper-Statements:thm:gtm-closed-ElEq-1}{%
\isa{\isaconst{gml{\isacharunderscore}{\kern0pt}derF}\ \isavar{n}\ {\isacharparenleft}{\kern0pt}\isaconst{JElEq}\ {\isacharbrackleft}{\kern0pt}{\isacharbrackright}{\kern0pt}\ \isavar{a}\ \isavar{b}\ \isavar{A}{\isacharparenright}{\kern0pt}\ {\isasymLongrightarrow}\ \isaconst{gtm{\isacharunderscore}{\kern0pt}EL}\ {\isacharparenleft}{\kern0pt}\isaconst{gms{\isacharunderscore}{\kern0pt}erT}\ \isavar{A}{\isacharparenright}{\kern0pt}\ \isaconst{gmsV}\ {\isacharparenleft}{\kern0pt}\isaconst{gms{\isacharunderscore}{\kern0pt}erO}\ \isavar{a}{\isacharparenright}{\kern0pt}\ {\isacharparenleft}{\kern0pt}\isaconst{gms{\isacharunderscore}{\kern0pt}erO}\ \isavar{b}{\isacharparenright}{\kern0pt}}%
}%
\SNIP{Hybrids-Paper-Statements:thm:gtm-er-inst-0}{%
\isakeywordONE{thm}\isamarkupfalse%
\ gtm{\isacharunderscore}{\kern0pt}er{\isacharunderscore}{\kern0pt}inst%
\isanewline%
}%
\SNIP{Hybrids-Paper-Statements:thm:gtm-er-inst-1}{%
\isa{\isaconst{gms{\isacharunderscore}{\kern0pt}erO}\ {\isacharparenleft}{\kern0pt}\isaconst{gml{\isacharunderscore}{\kern0pt}instO}\ \isavar{a}\ \isavar{b}{\isacharparenright}{\kern0pt}\ {\isacharequal}{\kern0pt}\ \isaconst{gms{\isacharunderscore}{\kern0pt}subO}\ {\isacharparenleft}{\kern0pt}\isaconst{case{\isacharunderscore}{\kern0pt}nat}\ {\isacharparenleft}{\kern0pt}\isaconst{gms{\isacharunderscore}{\kern0pt}erO}\ \isavar{a}{\isacharparenright}{\kern0pt}\ \isaconst{gmsV}{\isacharparenright}{\kern0pt}\ {\isacharparenleft}{\kern0pt}\isaconst{gms{\isacharunderscore}{\kern0pt}erO}\ \isavar{b}{\isacharparenright}{\kern0pt}}%
}%
\SNIP{Hybrids-Paper-Statements:thm:gtm-er-inst2-0}{%
\isakeywordONE{thm}\isamarkupfalse%
\ gtm{\isacharunderscore}{\kern0pt}er{\isacharunderscore}{\kern0pt}inst{\isadigit{2}}%
\isanewline%
}%
\SNIP{Hybrids-Paper-Statements:thm:gtm-er-inst2-1}{%
\isa{\isaconst{gms{\isacharunderscore}{\kern0pt}erO}\ {\isacharparenleft}{\kern0pt}\isaconst{gml{\isacharunderscore}{\kern0pt}inst{\isadigit{2}}O}\ \isavar{a}\ \isavar{b}\ \isavar{d}{\isacharparenright}{\kern0pt}\ {\isacharequal}{\kern0pt}\ \isaconst{gms{\isacharunderscore}{\kern0pt}subO}\ {\isacharparenleft}{\kern0pt}\isaconst{case{\isacharunderscore}{\kern0pt}nat}\ {\isacharparenleft}{\kern0pt}\isaconst{gms{\isacharunderscore}{\kern0pt}erO}\ \isavar{b}{\isacharparenright}{\kern0pt}\ {\isacharparenleft}{\kern0pt}\isaconst{case{\isacharunderscore}{\kern0pt}nat}\ {\isacharparenleft}{\kern0pt}\isaconst{gms{\isacharunderscore}{\kern0pt}erO}\ \isavar{a}{\isacharparenright}{\kern0pt}\ \isaconst{gmsV}{\isacharparenright}{\kern0pt}{\isacharparenright}{\kern0pt}\ {\isacharparenleft}{\kern0pt}\isaconst{gms{\isacharunderscore}{\kern0pt}erO}\ \isavar{d}{\isacharparenright}{\kern0pt}}%
}%
\SNIP{Hybrids-Paper-Statements:thm:gtm-er-inv-0}{%
\isakeywordONE{thm}\isamarkupfalse%
\ gtm{\isacharunderscore}{\kern0pt}er{\isacharunderscore}{\kern0pt}inv%
\isanewline%
}%
\SNIP{Hybrids-Paper-Statements:thm:gtm-er-inv-1}{%
\isa{{\isacharparenleft}{\kern0pt}\isaconst{gms{\isacharunderscore}{\kern0pt}erO}\ \isavar{t}\ {\isacharequal}{\kern0pt}\ \isaconst{gmsApp}\ \isavar{x}\ \isavar{y}{\isacharparenright}{\kern0pt}\ {\isacharequal}{\kern0pt}\ {\isacharparenleft}{\kern0pt}{\isasymexists}\isabound{f}\ \isabound{a}{\isachardot}{\kern0pt}\ \isavar{t}\ {\isacharequal}{\kern0pt}\ \isaconst{gmlApp}\ \isabound{f}\ \isabound{a}\ {\isasymand}\ \isaconst{gms{\isacharunderscore}{\kern0pt}erO}\ \isabound{f}\ {\isacharequal}{\kern0pt}\ \isavar{x}\ {\isasymand}\ \isaconst{gms{\isacharunderscore}{\kern0pt}erO}\ \isabound{a}\ {\isacharequal}{\kern0pt}\ \isavar{y}{\isacharparenright}{\kern0pt}\isasep\isanewline%
}%
\SNIP{Hybrids-Paper-Statements:thm:gtm-er-inv-2}{%
{\isacharparenleft}{\kern0pt}\isaconst{gms{\isacharunderscore}{\kern0pt}erO}\ \isavar{t}\ {\isacharequal}{\kern0pt}\ \isaconst{gmsLam}\ \isavar{b}{\isacharparenright}{\kern0pt}\ {\isacharequal}{\kern0pt}\ {\isacharparenleft}{\kern0pt}{\isasymexists}\isabound{A}\ \isabound{b{\isacharprime}{\kern0pt}}{\isachardot}{\kern0pt}\ \isavar{t}\ {\isacharequal}{\kern0pt}\ \isaconst{gmlLam}\ \isabound{A}\ \isabound{b{\isacharprime}{\kern0pt}}\ {\isasymand}\ \isaconst{gms{\isacharunderscore}{\kern0pt}erO}\ \isabound{b{\isacharprime}{\kern0pt}}\ {\isacharequal}{\kern0pt}\ \isavar{b}{\isacharparenright}{\kern0pt}\isasep\isanewline%
}%
\SNIP{Hybrids-Paper-Statements:thm:gtm-er-inv-3}{%
{\isacharparenleft}{\kern0pt}\isaconst{gms{\isacharunderscore}{\kern0pt}erO}\ \isavar{t}\ {\isacharequal}{\kern0pt}\ \isaconst{gmsPair}\ \isavar{x}\ \isavar{y}{\isacharparenright}{\kern0pt}\ {\isacharequal}{\kern0pt}\ {\isacharparenleft}{\kern0pt}{\isasymexists}\isabound{a}\ \isabound{b}{\isachardot}{\kern0pt}\ \isavar{t}\ {\isacharequal}{\kern0pt}\ \isaconst{gmlPair}\ \isabound{a}\ \isabound{b}\ {\isasymand}\ \isaconst{gms{\isacharunderscore}{\kern0pt}erO}\ \isabound{a}\ {\isacharequal}{\kern0pt}\ \isavar{x}\ {\isasymand}\ \isaconst{gms{\isacharunderscore}{\kern0pt}erO}\ \isabound{b}\ {\isacharequal}{\kern0pt}\ \isavar{y}{\isacharparenright}{\kern0pt}\isasep\isanewline%
}%
\SNIP{Hybrids-Paper-Statements:thm:gtm-er-inv-4}{%
{\isacharparenleft}{\kern0pt}\isaconst{gms{\isacharunderscore}{\kern0pt}erO}\ \isavar{t}\ {\isacharequal}{\kern0pt}\ \isaconst{gmsE}\ \isavar{x}\ \isavar{y}{\isacharparenright}{\kern0pt}\ {\isacharequal}{\kern0pt}\ {\isacharparenleft}{\kern0pt}{\isasymexists}\isabound{C}\ \isabound{d}\ \isabound{c}{\isachardot}{\kern0pt}\ \isavar{t}\ {\isacharequal}{\kern0pt}\ \isaconst{gmlSpl}\ \isabound{C}\ \isabound{d}\ \isabound{c}\ {\isasymand}\ \isaconst{gms{\isacharunderscore}{\kern0pt}erO}\ \isabound{c}\ {\isacharequal}{\kern0pt}\ \isavar{x}\ {\isasymand}\ \isaconst{gms{\isacharunderscore}{\kern0pt}erO}\ \isabound{d}\ {\isacharequal}{\kern0pt}\ \isavar{y}{\isacharparenright}{\kern0pt}\isasep\isanewline%
}%
\SNIP{Hybrids-Paper-Statements:thm:gtm-er-inv-5}{%
{\isacharparenleft}{\kern0pt}\isaconst{gms{\isacharunderscore}{\kern0pt}erO}\ \isavar{t}\ {\isacharequal}{\kern0pt}\ \isaconst{gmsInl}\ \isavar{x}{\isacharparenright}{\kern0pt}\ {\isacharequal}{\kern0pt}\ {\isacharparenleft}{\kern0pt}{\isasymexists}\isabound{a}{\isachardot}{\kern0pt}\ \isavar{t}\ {\isacharequal}{\kern0pt}\ \isaconst{gmlInl}\ \isabound{a}\ {\isasymand}\ \isaconst{gms{\isacharunderscore}{\kern0pt}erO}\ \isabound{a}\ {\isacharequal}{\kern0pt}\ \isavar{x}{\isacharparenright}{\kern0pt}\isasep\isanewline%
}%
\SNIP{Hybrids-Paper-Statements:thm:gtm-er-inv-6}{%
{\isacharparenleft}{\kern0pt}\isaconst{gms{\isacharunderscore}{\kern0pt}erO}\ \isavar{t}\ {\isacharequal}{\kern0pt}\ \isaconst{gmsInr}\ \isavar{x}{\isacharparenright}{\kern0pt}\ {\isacharequal}{\kern0pt}\ {\isacharparenleft}{\kern0pt}{\isasymexists}\isabound{a}{\isachardot}{\kern0pt}\ \isavar{t}\ {\isacharequal}{\kern0pt}\ \isaconst{gmlInr}\ \isabound{a}\ {\isasymand}\ \isaconst{gms{\isacharunderscore}{\kern0pt}erO}\ \isabound{a}\ {\isacharequal}{\kern0pt}\ \isavar{x}{\isacharparenright}{\kern0pt}\isasep\isanewline%
}%
\SNIP{Hybrids-Paper-Statements:thm:gtm-er-inv-7}{%
{\isacharparenleft}{\kern0pt}\isaconst{gms{\isacharunderscore}{\kern0pt}erO}\ \isavar{t}\ {\isacharequal}{\kern0pt}\ \isaconst{gmsD}\ \isavar{x}\ \isavar{y}\ \isavar{z}{\isacharparenright}{\kern0pt}\ {\isacharequal}{\kern0pt}\ {\isacharparenleft}{\kern0pt}{\isasymexists}\isabound{C}\ \isabound{d}\ \isabound{e}\ \isabound{c}{\isachardot}{\kern0pt}\ \isavar{t}\ {\isacharequal}{\kern0pt}\ \isaconst{gmlCase}\ \isabound{C}\ \isabound{d}\ \isabound{e}\ \isabound{c}\ {\isasymand}\ \isaconst{gms{\isacharunderscore}{\kern0pt}erO}\ \isabound{c}\ {\isacharequal}{\kern0pt}\ \isavar{x}\ {\isasymand}\ \isaconst{gms{\isacharunderscore}{\kern0pt}erO}\ \isabound{d}\ {\isacharequal}{\kern0pt}\ \isavar{y}\ {\isasymand}\ \isaconst{gms{\isacharunderscore}{\kern0pt}erO}\ \isabound{e}\ {\isacharequal}{\kern0pt}\ \isavar{z}{\isacharparenright}{\kern0pt}\isasep\isanewline%
}%
\SNIP{Hybrids-Paper-Statements:thm:gtm-er-inv-8}{%
{\isacharparenleft}{\kern0pt}\isaconst{gms{\isacharunderscore}{\kern0pt}erO}\ \isavar{t}\ {\isacharequal}{\kern0pt}\ \isaconst{gmsFinEl}\ \isavar{k}\ \isavar{m}{\isacharparenright}{\kern0pt}\ {\isacharequal}{\kern0pt}\ {\isacharparenleft}{\kern0pt}\isavar{t}\ {\isacharequal}{\kern0pt}\ \isaconst{gmlFinEl}\ \isavar{k}\ \isavar{m}{\isacharparenright}{\kern0pt}\isasep\isanewline%
}%
\SNIP{Hybrids-Paper-Statements:thm:gtm-er-inv-9}{%
{\isacharparenleft}{\kern0pt}\isaconst{gms{\isacharunderscore}{\kern0pt}erO}\ \isavar{t}\ {\isacharequal}{\kern0pt}\ \isaconst{gmsFinRec}\ \isavar{k}\ \isavar{x}\ \isavar{xs}{\isacharparenright}{\kern0pt}\ {\isacharequal}{\kern0pt}\ {\isacharparenleft}{\kern0pt}{\isasymexists}\isabound{C}\ \isabound{cs}\ \isabound{c}{\isachardot}{\kern0pt}\ \isavar{t}\ {\isacharequal}{\kern0pt}\ \isaconst{gmlFinRec}\ \isavar{k}\ \isabound{C}\ \isabound{cs}\ \isabound{c}\ {\isasymand}\ \isaconst{gms{\isacharunderscore}{\kern0pt}erO}\ \isabound{c}\ {\isacharequal}{\kern0pt}\ \isavar{x}\ {\isasymand}\ \isaconst{map}\ \isaconst{gms{\isacharunderscore}{\kern0pt}erO}\ \isabound{cs}\ {\isacharequal}{\kern0pt}\ \isavar{xs}{\isacharparenright}{\kern0pt}\isasep\isanewline%
}%
\SNIP{Hybrids-Paper-Statements:thm:gtm-er-inv-10}{%
{\isacharparenleft}{\kern0pt}\isaconst{gms{\isacharunderscore}{\kern0pt}erO}\ \isavar{t}\ {\isacharequal}{\kern0pt}\ \isaconst{gmsZero}{\isacharparenright}{\kern0pt}\ {\isacharequal}{\kern0pt}\ {\isacharparenleft}{\kern0pt}\isavar{t}\ {\isacharequal}{\kern0pt}\ \isaconst{gmlZero}{\isacharparenright}{\kern0pt}\isasep\isanewline%
}%
\SNIP{Hybrids-Paper-Statements:thm:gtm-er-inv-11}{%
{\isacharparenleft}{\kern0pt}\isaconst{gms{\isacharunderscore}{\kern0pt}erO}\ \isavar{t}\ {\isacharequal}{\kern0pt}\ \isaconst{gmsSuc}\ \isavar{x}{\isacharparenright}{\kern0pt}\ {\isacharequal}{\kern0pt}\ {\isacharparenleft}{\kern0pt}{\isasymexists}\isabound{a}{\isachardot}{\kern0pt}\ \isavar{t}\ {\isacharequal}{\kern0pt}\ \isaconst{gmlSuc}\ \isabound{a}\ {\isasymand}\ \isaconst{gms{\isacharunderscore}{\kern0pt}erO}\ \isabound{a}\ {\isacharequal}{\kern0pt}\ \isavar{x}{\isacharparenright}{\kern0pt}\isasep\isanewline%
}%
\SNIP{Hybrids-Paper-Statements:thm:gtm-er-inv-12}{%
{\isacharparenleft}{\kern0pt}\isaconst{gms{\isacharunderscore}{\kern0pt}erO}\ \isavar{t}\ {\isacharequal}{\kern0pt}\ \isaconst{gmsRec}\ \isavar{x}\ \isavar{y}\ \isavar{z}{\isacharparenright}{\kern0pt}\ {\isacharequal}{\kern0pt}\ {\isacharparenleft}{\kern0pt}{\isasymexists}\isabound{C}\ \isabound{zz}\ \isabound{s}\ \isabound{n}{\isachardot}{\kern0pt}\ \isavar{t}\ {\isacharequal}{\kern0pt}\ \isaconst{gmlRec}\ \isabound{C}\ \isabound{zz}\ \isabound{s}\ \isabound{n}\ {\isasymand}\ \isaconst{gms{\isacharunderscore}{\kern0pt}erO}\ \isabound{n}\ {\isacharequal}{\kern0pt}\ \isavar{x}\ {\isasymand}\ \isaconst{gms{\isacharunderscore}{\kern0pt}erO}\ \isabound{zz}\ {\isacharequal}{\kern0pt}\ \isavar{y}\ {\isasymand}\ \isaconst{gms{\isacharunderscore}{\kern0pt}erO}\ \isabound{s}\ {\isacharequal}{\kern0pt}\ \isavar{z}{\isacharparenright}{\kern0pt}\isasep\isanewline%
}%
\SNIP{Hybrids-Paper-Statements:thm:gtm-er-inv-13}{%
{\isacharparenleft}{\kern0pt}\isaconst{gms{\isacharunderscore}{\kern0pt}erO}\ \isavar{t}\ {\isacharequal}{\kern0pt}\ \isaconst{gmsRefl}{\isacharparenright}{\kern0pt}\ {\isacharequal}{\kern0pt}\ {\isacharparenleft}{\kern0pt}\isavar{t}\ {\isacharequal}{\kern0pt}\ \isaconst{gmlRefl}{\isacharparenright}{\kern0pt}\isasep\isanewline%
}%
\SNIP{Hybrids-Paper-Statements:thm:gtm-er-inv-14}{%
{\isacharparenleft}{\kern0pt}\isaconst{gms{\isacharunderscore}{\kern0pt}erO}\ \isavar{t}\ {\isacharequal}{\kern0pt}\ \isaconst{gmsJ}\ \isavar{x}\ \isavar{y}{\isacharparenright}{\kern0pt}\ {\isacharequal}{\kern0pt}\ \isaconst{False}}%
}%
\SNIP{Hybrids-Paper-Statements:thm:gtm-eval-Fin-0}{%
\isakeywordONE{thm}\isamarkupfalse%
\ gtm{\isacharunderscore}{\kern0pt}eval{\isacharunderscore}{\kern0pt}Fin%
\isanewline%
}%
\SNIP{Hybrids-Paper-Statements:thm:gtm-eval-Fin-1}{%
\isa{\isaconst{gml{\isacharunderscore}{\kern0pt}derF}\ \isavar{n}\ {\isacharparenleft}{\kern0pt}\isaconst{JEl}\ {\isacharbrackleft}{\kern0pt}{\isacharbrackright}{\kern0pt}\ \isavar{a}\ {\isacharparenleft}{\kern0pt}\isaconst{gmlFin}\ \isavar{k}{\isacharparenright}{\kern0pt}{\isacharparenright}{\kern0pt}\ {\isasymLongrightarrow}\ {\isasymexists}\isabound{m}{\isacharless}{\kern0pt}\isavar{k}{\isachardot}{\kern0pt}\ \isaconst{gtm{\isacharunderscore}{\kern0pt}gred}\ \isavar{a}\ {\isacharparenleft}{\kern0pt}\isaconst{gmlFinEl}\ \isavar{k}\ \isabound{m}{\isacharparenright}{\kern0pt}}%
}%
\SNIP{Hybrids-Paper-Statements:thm:gtm-gnv-iff-0}{%
\isakeywordONE{thm}\isamarkupfalse%
\ gtm{\isacharunderscore}{\kern0pt}gnv{\isacharunderscore}{\kern0pt}iff%
\isanewline%
}%
\SNIP{Hybrids-Paper-Statements:thm:gtm-gnv-iff-1}{%
\isa{\isaconst{gtm{\isacharunderscore}{\kern0pt}gnv}\ \isavar{a}\ \isavar{k}\ {\isacharequal}{\kern0pt}\ \isaconst{gtm{\isacharunderscore}{\kern0pt}nv}\ {\isacharparenleft}{\kern0pt}\isaconst{gms{\isacharunderscore}{\kern0pt}erO}\ \isavar{a}{\isacharparenright}{\kern0pt}\ \isavar{k}}%
}%
\SNIP{Hybrids-Paper-Statements:thm:gtm-gnv-num-0}{%
\isakeywordONE{thm}\isamarkupfalse%
\ gtm{\isacharunderscore}{\kern0pt}gnv{\isacharunderscore}{\kern0pt}num%
\isanewline%
}%
\SNIP{Hybrids-Paper-Statements:thm:gtm-gnv-num-1}{%
\isa{\isaconst{gtm{\isacharunderscore}{\kern0pt}gnv}\ {\isacharparenleft}{\kern0pt}\isaconst{gtm{\isacharunderscore}{\kern0pt}num}\ \isavar{k}{\isacharparenright}{\kern0pt}\ \isavar{k}}%
}%
\SNIP{Hybrids-Paper-Statements:thm:gtm-gnv-red-0}{%
\isakeywordONE{thm}\isamarkupfalse%
\ gtm{\isacharunderscore}{\kern0pt}gnv{\isacharunderscore}{\kern0pt}red%
\isanewline%
}%
\SNIP{Hybrids-Paper-Statements:thm:gtm-gnv-red-1}{%
\isa{\isaconst{gtm{\isacharunderscore}{\kern0pt}gnv}\ \isavar{a}\ \isavar{k}\ {\isasymLongrightarrow}\ \isaconst{gtm{\isacharunderscore}{\kern0pt}gstS}\isactrlsup {\isacharasterisk}{\kern0pt}\isactrlsup {\isacharasterisk}{\kern0pt}\ \isavar{a}\ {\isacharparenleft}{\kern0pt}\isaconst{gtm{\isacharunderscore}{\kern0pt}num}\ \isavar{k}{\isacharparenright}{\kern0pt}}%
}%
\SNIP{Hybrids-Paper-Statements:thm:gtm-gnv-unique-0}{%
\isakeywordONE{thm}\isamarkupfalse%
\ gtm{\isacharunderscore}{\kern0pt}gnv{\isacharunderscore}{\kern0pt}unique%
\isanewline%
}%
\SNIP{Hybrids-Paper-Statements:thm:gtm-gnv-unique-1}{%
\isa{{\isasymlbrakk}\isaconst{gtm{\isacharunderscore}{\kern0pt}gnv}\ \isavar{a}\ \isavar{k}{\isacharsemicolon}{\kern0pt}\ \isaconst{gtm{\isacharunderscore}{\kern0pt}gnv}\ \isavar{a}\ \isavar{k{\isacharprime}{\kern0pt}}{\isasymrbrakk}\ {\isasymLongrightarrow}\ \isavar{k}\ {\isacharequal}{\kern0pt}\ \isavar{k{\isacharprime}{\kern0pt}}}%
}%
\SNIP{Hybrids-Paper-Statements:thm:gtm-jEE-KC-TyOK-0}{%
\isakeywordONE{thm}\isamarkupfalse%
\ gtm{\isacharunderscore}{\kern0pt}jEE{\isacharunderscore}{\kern0pt}KC{\isacharunderscore}{\kern0pt}TyOK%
\isanewline%
}%
\SNIP{Hybrids-Paper-Statements:thm:gtm-jEE-KC-TyOK-1}{%
\isa{\isaconst{gtm{\isacharunderscore}{\kern0pt}jEE}\ {\isacharparenleft}{\kern0pt}\isavar{Z}\ {\isacharhash}{\kern0pt}\ \isaconst{gmsNat}\ {\isacharhash}{\kern0pt}\ \isavar{{\isasymDelta}}{\isacharparenright}{\kern0pt}\ \isavar{s}\ \isavar{s{\isacharprime}{\kern0pt}}\ \isavar{X}\ {\isasymLongrightarrow}\ \isaconst{gtm{\isacharunderscore}{\kern0pt}TyOK}\ {\isacharparenleft}{\kern0pt}\isaconst{gmsNat}\ {\isacharhash}{\kern0pt}\ \isavar{{\isasymDelta}}{\isacharparenright}{\kern0pt}\ \isavar{Z}}%
}%
\SNIP{Hybrids-Paper-Statements:thm:gtm-jEE-closed-0}{%
\isakeywordONE{thm}\isamarkupfalse%
\ gtm{\isacharunderscore}{\kern0pt}jEE{\isacharunderscore}{\kern0pt}closed%
\isanewline%
}%
\SNIP{Hybrids-Paper-Statements:thm:gtm-jEE-closed-1}{%
\isa{\isaconst{gtm{\isacharunderscore}{\kern0pt}jEE}\ {\isacharbrackleft}{\kern0pt}{\isacharbrackright}{\kern0pt}\ \isavar{x}\ \isavar{y}\ \isavar{X}\ {\isasymLongrightarrow}\ \isaconst{gtm{\isacharunderscore}{\kern0pt}EL}\ \isavar{X}\ \isaconst{gmsV}\ \isavar{x}\ \isavar{y}}%
}%
\SNIP{Hybrids-Paper-Statements:thm:gtm-nst-Lam-0}{%
\isakeywordONE{thm}\isamarkupfalse%
\ gtm{\isacharunderscore}{\kern0pt}nst{\isacharunderscore}{\kern0pt}Lam%
\isanewline%
}%
\SNIP{Hybrids-Paper-Statements:thm:gtm-nst-Lam-1}{%
\isa{{\isasymnot}\ \isaconst{gtm{\isacharunderscore}{\kern0pt}st}\ {\isacharparenleft}{\kern0pt}\isaconst{gmsLam}\ \isavar{b}{\isacharparenright}{\kern0pt}\ \isavar{x}}%
}%
\SNIP{Hybrids-Paper-Statements:thm:gtm-nv-Suc-0}{%
\isakeywordONE{thm}\isamarkupfalse%
\ gtm{\isacharunderscore}{\kern0pt}nv{\isacharunderscore}{\kern0pt}Suc%
\isanewline%
}%
\SNIP{Hybrids-Paper-Statements:thm:gtm-nv-Suc-1}{%
\isa{\isaconst{gtm{\isacharunderscore}{\kern0pt}nv}\ {\isacharparenleft}{\kern0pt}\isaconst{gmsSuc}\ \isavar{u}{\isacharparenright}{\kern0pt}\ \isavar{k}\ {\isacharequal}{\kern0pt}\ {\isacharparenleft}{\kern0pt}{\isasymexists}\isabound{k{\isacharprime}{\kern0pt}}{\isachardot}{\kern0pt}\ \isavar{k}\ {\isacharequal}{\kern0pt}\ \isaconst{Suc}\ \isabound{k{\isacharprime}{\kern0pt}}\ {\isasymand}\ \isaconst{gtm{\isacharunderscore}{\kern0pt}nv}\ \isavar{u}\ \isabound{k{\isacharprime}{\kern0pt}}{\isacharparenright}{\kern0pt}}%
}%
\SNIP{Hybrids-Paper-Statements:thm:gtm-nv-Zero-0}{%
\isakeywordONE{thm}\isamarkupfalse%
\ gtm{\isacharunderscore}{\kern0pt}nv{\isacharunderscore}{\kern0pt}Zero%
\isanewline%
}%
\SNIP{Hybrids-Paper-Statements:thm:gtm-nv-Zero-1}{%
\isa{\isaconst{gtm{\isacharunderscore}{\kern0pt}nv}\ \isaconst{gmsZero}\ \isavar{k}\ {\isacharequal}{\kern0pt}\ {\isacharparenleft}{\kern0pt}\isavar{k}\ {\isacharequal}{\kern0pt}\ {\isadigit{0}}{\isacharparenright}{\kern0pt}}%
}%
\SNIP{Hybrids-Paper-Statements:thm:gtm-nv-exp-0}{%
\isakeywordONE{thm}\isamarkupfalse%
\ gtm{\isacharunderscore}{\kern0pt}nv{\isacharunderscore}{\kern0pt}exp%
\isanewline%
}%
\SNIP{Hybrids-Paper-Statements:thm:gtm-nv-exp-1}{%
\isa{{\isasymlbrakk}\isaconst{gtm{\isacharunderscore}{\kern0pt}nv}\ \isavar{c}\ \isavar{k}{\isacharsemicolon}{\kern0pt}\ \isaconst{gtm{\isacharunderscore}{\kern0pt}red}\ \isavar{d}\ \isavar{c}{\isasymrbrakk}\ {\isasymLongrightarrow}\ \isaconst{gtm{\isacharunderscore}{\kern0pt}nv}\ \isavar{d}\ \isavar{k}}%
}%
\SNIP{Hybrids-Paper-Statements:thm:gtm-nv-snum-0}{%
\isakeywordONE{thm}\isamarkupfalse%
\ gtm{\isacharunderscore}{\kern0pt}nv{\isacharunderscore}{\kern0pt}snum%
\isanewline%
}%
\SNIP{Hybrids-Paper-Statements:thm:gtm-nv-snum-1}{%
\isa{\isaconst{gtm{\isacharunderscore}{\kern0pt}nv}\ {\isacharparenleft}{\kern0pt}\isaconst{gtm{\isacharunderscore}{\kern0pt}snum}\ \isavar{k}{\isacharparenright}{\kern0pt}\ \isavar{k}}%
}%
\SNIP{Hybrids-Paper-Statements:thm:gtm-nv-unique-0}{%
\isakeywordONE{thm}\isamarkupfalse%
\ gtm{\isacharunderscore}{\kern0pt}nv{\isacharunderscore}{\kern0pt}unique%
\isanewline%
}%
\SNIP{Hybrids-Paper-Statements:thm:gtm-nv-unique-1}{%
\isa{{\isasymlbrakk}\isaconst{gtm{\isacharunderscore}{\kern0pt}nv}\ \isavar{c}\ \isavar{k}{\isacharsemicolon}{\kern0pt}\ \isaconst{gtm{\isacharunderscore}{\kern0pt}nv}\ \isavar{c}\ \isavar{k{\isacharprime}{\kern0pt}}{\isasymrbrakk}\ {\isasymLongrightarrow}\ \isavar{k}\ {\isacharequal}{\kern0pt}\ \isavar{k{\isacharprime}{\kern0pt}}}%
}%
\SNIP{Hybrids-Paper-Statements:thm:gtm-per-0}{%
\isakeywordONE{thm}\isamarkupfalse%
\ gtm{\isacharunderscore}{\kern0pt}per%
\isanewline%
}%
\SNIP{Hybrids-Paper-Statements:thm:gtm-per-1}{%
\isa{\isaconst{gtm{\isacharunderscore}{\kern0pt}PER}\ \isavar{A}}%
}%
\SNIP{Hybrids-Paper-Statements:thm:gtm-rec-ind-0}{%
\isakeywordONE{thm}\isamarkupfalse%
\ gtm{\isacharunderscore}{\kern0pt}rec{\isacharunderscore}{\kern0pt}ind%
\isanewline%
}%
\SNIP{Hybrids-Paper-Statements:thm:gtm-rec-ind-1}{%
\isa{{\isasymlbrakk}\isaconst{gtm{\isacharunderscore}{\kern0pt}CR}\ \isavar{{\isasymDelta}}\ \isavar{{\isasymrho}}\ \isavar{{\isasymrho}{\isacharprime}{\kern0pt}}{\isacharsemicolon}{\kern0pt}\ \isaconst{gtm{\isacharunderscore}{\kern0pt}TyOK}\ {\isacharparenleft}{\kern0pt}\isaconst{gmsNat}\ {\isacharhash}{\kern0pt}\ \isavar{{\isasymDelta}}{\isacharparenright}{\kern0pt}\ \isavar{Z}{\isacharsemicolon}{\kern0pt}\ \isaconst{gtm{\isacharunderscore}{\kern0pt}jEE}\ \isavar{{\isasymDelta}}\ \isavar{y}\ \isavar{y{\isacharprime}{\kern0pt}}\ {\isacharparenleft}{\kern0pt}\isaconst{gms{\isacharunderscore}{\kern0pt}subT}\ {\isacharparenleft}{\kern0pt}\isaconst{case{\isacharunderscore}{\kern0pt}nat}\ \isaconst{gmsZero}\ \isaconst{gmsV}{\isacharparenright}{\kern0pt}\ \isavar{Z}{\isacharparenright}{\kern0pt}{\isacharsemicolon}{\kern0pt}\ \isaconst{gtm{\isacharunderscore}{\kern0pt}jEE}\ {\isacharparenleft}{\kern0pt}\isavar{Z}\ {\isacharhash}{\kern0pt}\ \isaconst{gmsNat}\ {\isacharhash}{\kern0pt}\ \isavar{{\isasymDelta}}{\isacharparenright}{\kern0pt}\ \isavar{s}\ \isavar{s{\isacharprime}{\kern0pt}}\ {\isacharparenleft}{\kern0pt}\isaconst{gms{\isacharunderscore}{\kern0pt}subT}\ {\isacharparenleft}{\kern0pt}\isaconst{case{\isacharunderscore}{\kern0pt}nat}\ {\isacharparenleft}{\kern0pt}\isaconst{gmsSuc}\ {\isacharparenleft}{\kern0pt}\isaconst{gmsV}\ {\isacharparenleft}{\kern0pt}\isaconst{Suc}\ {\isadigit{0}}{\isacharparenright}{\kern0pt}{\isacharparenright}{\kern0pt}{\isacharparenright}{\kern0pt}\ {\isacharparenleft}{\kern0pt}{\isasymlambda}\isabound{i}{\isachardot}{\kern0pt}\ \isaconst{gmsV}\ {\isacharparenleft}{\kern0pt}\isaconst{Suc}\ {\isacharparenleft}{\kern0pt}\isaconst{Suc}\ \isabound{i}{\isacharparenright}{\kern0pt}{\isacharparenright}{\kern0pt}{\isacharparenright}{\kern0pt}{\isacharparenright}{\kern0pt}\ \isavar{Z}{\isacharparenright}{\kern0pt}{\isacharsemicolon}{\kern0pt}\ \isaconst{gtm{\isacharunderscore}{\kern0pt}nv}\ \isavar{u}\ \isavar{k}{\isacharsemicolon}{\kern0pt}\ \isaconst{gtm{\isacharunderscore}{\kern0pt}nv}\ \isavar{u{\isacharprime}{\kern0pt}}\ \isavar{k}{\isasymrbrakk}\ {\isasymLongrightarrow}\ \isaconst{gtm{\isacharunderscore}{\kern0pt}EL}\ \isavar{Z}\ {\isacharparenleft}{\kern0pt}\isaconst{case{\isacharunderscore}{\kern0pt}nat}\ \isavar{u}\ \isavar{{\isasymrho}}{\isacharparenright}{\kern0pt}\ {\isacharparenleft}{\kern0pt}\isaconst{gmsRec}\ \isavar{u}\ {\isacharparenleft}{\kern0pt}\isaconst{gms{\isacharunderscore}{\kern0pt}subO}\ \isavar{{\isasymrho}}\ \isavar{y}{\isacharparenright}{\kern0pt}\ {\isacharparenleft}{\kern0pt}\isaconst{gms{\isacharunderscore}{\kern0pt}subO}\ {\isacharparenleft}{\kern0pt}\isaconst{gms{\isacharunderscore}{\kern0pt}upS}\ {\isacharparenleft}{\kern0pt}\isaconst{gms{\isacharunderscore}{\kern0pt}upS}\ \isavar{{\isasymrho}}{\isacharparenright}{\kern0pt}{\isacharparenright}{\kern0pt}\ \isavar{s}{\isacharparenright}{\kern0pt}{\isacharparenright}{\kern0pt}\ {\isacharparenleft}{\kern0pt}\isaconst{gmsRec}\ \isavar{u{\isacharprime}{\kern0pt}}\ {\isacharparenleft}{\kern0pt}\isaconst{gms{\isacharunderscore}{\kern0pt}subO}\ \isavar{{\isasymrho}{\isacharprime}{\kern0pt}}\ \isavar{y{\isacharprime}{\kern0pt}}{\isacharparenright}{\kern0pt}\ {\isacharparenleft}{\kern0pt}\isaconst{gms{\isacharunderscore}{\kern0pt}subO}\ {\isacharparenleft}{\kern0pt}\isaconst{gms{\isacharunderscore}{\kern0pt}upS}\ {\isacharparenleft}{\kern0pt}\isaconst{gms{\isacharunderscore}{\kern0pt}upS}\ \isavar{{\isasymrho}{\isacharprime}{\kern0pt}}{\isacharparenright}{\kern0pt}{\isacharparenright}{\kern0pt}\ \isavar{s{\isacharprime}{\kern0pt}}{\isacharparenright}{\kern0pt}{\isacharparenright}{\kern0pt}}%
}%
\SNIP{Hybrids-Paper-Statements:thm:gtm-red-J-0}{%
\isakeywordONE{thm}\isamarkupfalse%
\ gtm{\isacharunderscore}{\kern0pt}red{\isacharunderscore}{\kern0pt}J%
\isanewline%
}%
\SNIP{Hybrids-Paper-Statements:thm:gtm-red-J-1}{%
\isa{\isaconst{gtm{\isacharunderscore}{\kern0pt}red}\ \isavar{c}\ \isaconst{gmsRefl}\ {\isasymLongrightarrow}\ \isaconst{gtm{\isacharunderscore}{\kern0pt}red}\ {\isacharparenleft}{\kern0pt}\isaconst{gmsJ}\ \isavar{c}\ \isavar{d}{\isacharparenright}{\kern0pt}\ \isavar{d}}%
}%
\SNIP{Hybrids-Paper-Statements:thm:gtm-red-det-0}{%
\isakeywordONE{thm}\isamarkupfalse%
\ gtm{\isacharunderscore}{\kern0pt}red{\isacharunderscore}{\kern0pt}det%
\isanewline%
}%
\SNIP{Hybrids-Paper-Statements:thm:gtm-red-det-1}{%
\isa{{\isasymlbrakk}\isaconst{gtm{\isacharunderscore}{\kern0pt}red}\ \isavar{a}\ \isavar{b}{\isacharsemicolon}{\kern0pt}\ \isaconst{gtm{\isacharunderscore}{\kern0pt}red}\ \isavar{a}\ \isavar{c}{\isasymrbrakk}\ {\isasymLongrightarrow}\ \isaconst{gtm{\isacharunderscore}{\kern0pt}red}\ \isavar{b}\ \isavar{c}\ {\isasymor}\ \isaconst{gtm{\isacharunderscore}{\kern0pt}red}\ \isavar{c}\ \isavar{b}}%
}%
\SNIP{Hybrids-Paper-Statements:thm:gtm-red-nf2-0}{%
\isakeywordONE{thm}\isamarkupfalse%
\ gtm{\isacharunderscore}{\kern0pt}red{\isacharunderscore}{\kern0pt}nf{\isadigit{2}}%
\isanewline%
}%
\SNIP{Hybrids-Paper-Statements:thm:gtm-red-nf2-1}{%
\isa{{\isasymlbrakk}\isaconst{gtm{\isacharunderscore}{\kern0pt}red}\ \isavar{a}\ \isavar{b}{\isacharsemicolon}{\kern0pt}\ \isaconst{gtm{\isacharunderscore}{\kern0pt}red}\ \isavar{a}\ \isavar{c}{\isacharsemicolon}{\kern0pt}\ {\isasymAnd}\isabound{x}{\isachardot}{\kern0pt}\ {\isasymnot}\ \isaconst{gtm{\isacharunderscore}{\kern0pt}st}\ \isavar{b}\ \isabound{x}{\isacharsemicolon}{\kern0pt}\ {\isasymAnd}\isabound{x}{\isachardot}{\kern0pt}\ {\isasymnot}\ \isaconst{gtm{\isacharunderscore}{\kern0pt}st}\ \isavar{c}\ \isabound{x}{\isasymrbrakk}\ {\isasymLongrightarrow}\ \isavar{b}\ {\isacharequal}{\kern0pt}\ \isavar{c}}%
}%
\SNIP{Hybrids-Paper-Statements:thm:gtm-red-trans-0}{%
\isakeywordONE{thm}\isamarkupfalse%
\ gtm{\isacharunderscore}{\kern0pt}red{\isacharunderscore}{\kern0pt}trans%
\isanewline%
}%
\SNIP{Hybrids-Paper-Statements:thm:gtm-red-trans-1}{%
\isa{{\isasymlbrakk}\isaconst{gtm{\isacharunderscore}{\kern0pt}red}\ \isavar{a}\ \isavar{b}{\isacharsemicolon}{\kern0pt}\ \isaconst{gtm{\isacharunderscore}{\kern0pt}red}\ \isavar{b}\ \isavar{c}{\isasymrbrakk}\ {\isasymLongrightarrow}\ \isaconst{gtm{\isacharunderscore}{\kern0pt}red}\ \isavar{a}\ \isavar{c}}%
}%
\SNIP{Hybrids-Paper-Statements:thm:gtm-red-val-0}{%
\isakeywordONE{thm}\isamarkupfalse%
\ gtm{\isacharunderscore}{\kern0pt}red{\isacharunderscore}{\kern0pt}val%
\isanewline%
}%
\SNIP{Hybrids-Paper-Statements:thm:gtm-red-val-1}{%
\isa{{\isasymlbrakk}\isaconst{gtm{\isacharunderscore}{\kern0pt}red}\ \isavar{a}\ {\isacharparenleft}{\kern0pt}\isaconst{gmsPair}\ \isavar{x}\ \isavar{y}{\isacharparenright}{\kern0pt}{\isacharsemicolon}{\kern0pt}\ \isaconst{gtm{\isacharunderscore}{\kern0pt}red}\ \isavar{a}\ {\isacharparenleft}{\kern0pt}\isaconst{gmsPair}\ \isavar{x{\isacharprime}{\kern0pt}}\ \isavar{y{\isacharprime}{\kern0pt}}{\isacharparenright}{\kern0pt}{\isasymrbrakk}\ {\isasymLongrightarrow}\ \isavar{x}\ {\isacharequal}{\kern0pt}\ \isavar{x{\isacharprime}{\kern0pt}}\ {\isasymand}\ \isavar{y}\ {\isacharequal}{\kern0pt}\ \isavar{y{\isacharprime}{\kern0pt}}\isasep\isanewline%
}%
\SNIP{Hybrids-Paper-Statements:thm:gtm-red-val-2}{%
{\isasymlbrakk}\isaconst{gtm{\isacharunderscore}{\kern0pt}red}\ \isavar{a}\ {\isacharparenleft}{\kern0pt}\isaconst{gmsInl}\ \isavar{x}{\isacharparenright}{\kern0pt}{\isacharsemicolon}{\kern0pt}\ \isaconst{gtm{\isacharunderscore}{\kern0pt}red}\ \isavar{a}\ {\isacharparenleft}{\kern0pt}\isaconst{gmsInl}\ \isavar{x{\isacharprime}{\kern0pt}}{\isacharparenright}{\kern0pt}{\isasymrbrakk}\ {\isasymLongrightarrow}\ \isavar{x}\ {\isacharequal}{\kern0pt}\ \isavar{x{\isacharprime}{\kern0pt}}\isasep\isanewline%
}%
\SNIP{Hybrids-Paper-Statements:thm:gtm-red-val-3}{%
{\isasymlbrakk}\isaconst{gtm{\isacharunderscore}{\kern0pt}red}\ \isavar{a}\ {\isacharparenleft}{\kern0pt}\isaconst{gmsInr}\ \isavar{x}{\isacharparenright}{\kern0pt}{\isacharsemicolon}{\kern0pt}\ \isaconst{gtm{\isacharunderscore}{\kern0pt}red}\ \isavar{a}\ {\isacharparenleft}{\kern0pt}\isaconst{gmsInr}\ \isavar{x{\isacharprime}{\kern0pt}}{\isacharparenright}{\kern0pt}{\isasymrbrakk}\ {\isasymLongrightarrow}\ \isavar{x}\ {\isacharequal}{\kern0pt}\ \isavar{x{\isacharprime}{\kern0pt}}\isasep\isanewline%
}%
\SNIP{Hybrids-Paper-Statements:thm:gtm-red-val-4}{%
{\isasymlbrakk}\isaconst{gtm{\isacharunderscore}{\kern0pt}red}\ \isavar{a}\ {\isacharparenleft}{\kern0pt}\isaconst{gmsInl}\ \isavar{x}{\isacharparenright}{\kern0pt}{\isacharsemicolon}{\kern0pt}\ \isaconst{gtm{\isacharunderscore}{\kern0pt}red}\ \isavar{a}\ {\isacharparenleft}{\kern0pt}\isaconst{gmsInr}\ \isavar{x{\isacharprime}{\kern0pt}}{\isacharparenright}{\kern0pt}{\isasymrbrakk}\ {\isasymLongrightarrow}\ \isaconst{False}\isasep\isanewline%
}%
\SNIP{Hybrids-Paper-Statements:thm:gtm-red-val-5}{%
{\isasymlbrakk}\isaconst{gtm{\isacharunderscore}{\kern0pt}red}\ \isavar{a}\ {\isacharparenleft}{\kern0pt}\isaconst{gmsFinEl}\ \isavar{n}\ \isavar{m}{\isacharparenright}{\kern0pt}{\isacharsemicolon}{\kern0pt}\ \isaconst{gtm{\isacharunderscore}{\kern0pt}red}\ \isavar{a}\ {\isacharparenleft}{\kern0pt}\isaconst{gmsFinEl}\ \isavar{n{\isacharprime}{\kern0pt}}\ \isavar{m{\isacharprime}{\kern0pt}}{\isacharparenright}{\kern0pt}{\isasymrbrakk}\ {\isasymLongrightarrow}\ \isavar{n}\ {\isacharequal}{\kern0pt}\ \isavar{n{\isacharprime}{\kern0pt}}\ {\isasymand}\ \isavar{m}\ {\isacharequal}{\kern0pt}\ \isavar{m{\isacharprime}{\kern0pt}}\isasep\isanewline%
}%
\SNIP{Hybrids-Paper-Statements:thm:gtm-red-val-6}{%
{\isasymlbrakk}\isaconst{gtm{\isacharunderscore}{\kern0pt}red}\ \isavar{a}\ \isaconst{gmsZero}{\isacharsemicolon}{\kern0pt}\ \isaconst{gtm{\isacharunderscore}{\kern0pt}red}\ \isavar{a}\ {\isacharparenleft}{\kern0pt}\isaconst{gmsSuc}\ \isavar{u}{\isacharparenright}{\kern0pt}{\isasymrbrakk}\ {\isasymLongrightarrow}\ \isaconst{False}\isasep\isanewline%
}%
\SNIP{Hybrids-Paper-Statements:thm:gtm-red-val-7}{%
{\isasymlbrakk}\isaconst{gtm{\isacharunderscore}{\kern0pt}red}\ \isavar{a}\ {\isacharparenleft}{\kern0pt}\isaconst{gmsSuc}\ \isavar{u}{\isacharparenright}{\kern0pt}{\isacharsemicolon}{\kern0pt}\ \isaconst{gtm{\isacharunderscore}{\kern0pt}red}\ \isavar{a}\ {\isacharparenleft}{\kern0pt}\isaconst{gmsSuc}\ \isavar{u{\isacharprime}{\kern0pt}}{\isacharparenright}{\kern0pt}{\isasymrbrakk}\ {\isasymLongrightarrow}\ \isavar{u}\ {\isacharequal}{\kern0pt}\ \isavar{u{\isacharprime}{\kern0pt}}}%
}%
\SNIP{Hybrids-Paper-Statements:thm:gtm-s-assum-0}{%
\isakeywordONE{thm}\isamarkupfalse%
\ gtm{\isacharunderscore}{\kern0pt}s{\isacharunderscore}{\kern0pt}assum%
\isanewline%
}%
\SNIP{Hybrids-Paper-Statements:thm:gtm-s-assum-1}{%
\isa{{\isasymlbrakk}\isaconst{gtm{\isacharunderscore}{\kern0pt}jC}\ \isavar{{\isasymGamma}}{\isacharsemicolon}{\kern0pt}\ \isavar{i}\ {\isacharless}{\kern0pt}\ \isaconst{length}\ \isavar{{\isasymGamma}}{\isasymrbrakk}\ {\isasymLongrightarrow}\ \isaconst{gtm{\isacharunderscore}{\kern0pt}jE}\ \isavar{{\isasymGamma}}\ {\isacharparenleft}{\kern0pt}\isaconst{gmsV}\ \isavar{i}{\isacharparenright}{\kern0pt}\ {\isacharparenleft}{\kern0pt}\isaconst{gms{\isacharunderscore}{\kern0pt}subT}\ {\isacharparenleft}{\kern0pt}{\isasymlambda}\isabound{j}{\isachardot}{\kern0pt}\ \isaconst{gmsV}\ {\isacharparenleft}{\kern0pt}\isaconst{Suc}\ {\isacharparenleft}{\kern0pt}\isavar{i}\ {\isacharplus}{\kern0pt}\ \isabound{j}{\isacharparenright}{\kern0pt}{\isacharparenright}{\kern0pt}{\isacharparenright}{\kern0pt}\ {\isacharparenleft}{\kern0pt}\isavar{{\isasymGamma}}\ {\isacharbang}{\kern0pt}\ \isavar{i}{\isacharparenright}{\kern0pt}{\isacharparenright}{\kern0pt}}%
}%
\SNIP{Hybrids-Paper-Statements:thm:gtm-s-jBeta-0}{%
\isakeywordONE{thm}\isamarkupfalse%
\ gtm{\isacharunderscore}{\kern0pt}s{\isacharunderscore}{\kern0pt}jBeta%
\isanewline%
}%
\SNIP{Hybrids-Paper-Statements:thm:gtm-s-jBeta-1}{%
\isa{{\isasymlbrakk}\isaconst{gtm{\isacharunderscore}{\kern0pt}jEE}\ \isavar{{\isasymGamma}}\ \isavar{a}\ \isavar{b}\ \isavar{A}{\isacharsemicolon}{\kern0pt}\ \isaconst{gtm{\isacharunderscore}{\kern0pt}jE}\ \isavar{{\isasymGamma}}\ \isavar{d}\ {\isacharparenleft}{\kern0pt}\isaconst{gms{\isacharunderscore}{\kern0pt}subT}\ {\isacharparenleft}{\kern0pt}\isaconst{case{\isacharunderscore}{\kern0pt}nat}\ \isaconst{gmsRefl}\ \isaconst{gmsV}{\isacharparenright}{\kern0pt}\ \isavar{C}{\isacharparenright}{\kern0pt}{\isacharsemicolon}{\kern0pt}\ \isaconst{gtm{\isacharunderscore}{\kern0pt}jT}\ {\isacharparenleft}{\kern0pt}\isaconst{gmsId}\ \isavar{A}\ \isavar{a}\ \isavar{b}\ {\isacharhash}{\kern0pt}\ \isavar{{\isasymGamma}}{\isacharparenright}{\kern0pt}\ \isavar{C}{\isacharsemicolon}{\kern0pt}\ \isaconst{gtm{\isacharunderscore}{\kern0pt}jT}\ \isavar{{\isasymGamma}}\ {\isacharparenleft}{\kern0pt}\isaconst{gms{\isacharunderscore}{\kern0pt}subT}\ {\isacharparenleft}{\kern0pt}\isaconst{case{\isacharunderscore}{\kern0pt}nat}\ \isaconst{gmsRefl}\ \isaconst{gmsV}{\isacharparenright}{\kern0pt}\ \isavar{C}{\isacharparenright}{\kern0pt}{\isasymrbrakk}\ {\isasymLongrightarrow}\ \isaconst{gtm{\isacharunderscore}{\kern0pt}jEE}\ \isavar{{\isasymGamma}}\ {\isacharparenleft}{\kern0pt}\isaconst{gmsJ}\ \isaconst{gmsRefl}\ \isavar{d}{\isacharparenright}{\kern0pt}\ \isavar{d}\ {\isacharparenleft}{\kern0pt}\isaconst{gms{\isacharunderscore}{\kern0pt}subT}\ {\isacharparenleft}{\kern0pt}\isaconst{case{\isacharunderscore}{\kern0pt}nat}\ \isaconst{gmsRefl}\ \isaconst{gmsV}{\isacharparenright}{\kern0pt}\ \isavar{C}{\isacharparenright}{\kern0pt}}%
}%
\SNIP{Hybrids-Paper-Statements:thm:gtm-s-jE-0}{%
\isakeywordONE{thm}\isamarkupfalse%
\ gtm{\isacharunderscore}{\kern0pt}s{\isacharunderscore}{\kern0pt}jE%
\isanewline%
}%
\SNIP{Hybrids-Paper-Statements:thm:gtm-s-jE-1}{%
\isa{{\isasymlbrakk}\isaconst{gtm{\isacharunderscore}{\kern0pt}jE}\ \isavar{{\isasymGamma}}\ \isavar{c}\ {\isacharparenleft}{\kern0pt}\isaconst{gmsId}\ \isavar{A}\ \isavar{a}\ \isavar{b}{\isacharparenright}{\kern0pt}{\isacharsemicolon}{\kern0pt}\ \isaconst{gtm{\isacharunderscore}{\kern0pt}jE}\ \isavar{{\isasymGamma}}\ \isavar{d}\ {\isacharparenleft}{\kern0pt}\isaconst{gms{\isacharunderscore}{\kern0pt}subT}\ {\isacharparenleft}{\kern0pt}\isaconst{case{\isacharunderscore}{\kern0pt}nat}\ \isaconst{gmsRefl}\ \isaconst{gmsV}{\isacharparenright}{\kern0pt}\ \isavar{C}{\isacharparenright}{\kern0pt}{\isacharsemicolon}{\kern0pt}\ \isaconst{gtm{\isacharunderscore}{\kern0pt}jT}\ {\isacharparenleft}{\kern0pt}\isaconst{gmsId}\ \isavar{A}\ \isavar{a}\ \isavar{b}\ {\isacharhash}{\kern0pt}\ \isavar{{\isasymGamma}}{\isacharparenright}{\kern0pt}\ \isavar{C}{\isacharsemicolon}{\kern0pt}\ \isaconst{gtm{\isacharunderscore}{\kern0pt}jT}\ \isavar{{\isasymGamma}}\ {\isacharparenleft}{\kern0pt}\isaconst{gms{\isacharunderscore}{\kern0pt}subT}\ {\isacharparenleft}{\kern0pt}\isaconst{case{\isacharunderscore}{\kern0pt}nat}\ \isavar{c}\ \isaconst{gmsV}{\isacharparenright}{\kern0pt}\ \isavar{C}{\isacharparenright}{\kern0pt}{\isasymrbrakk}\ {\isasymLongrightarrow}\ \isaconst{gtm{\isacharunderscore}{\kern0pt}jE}\ \isavar{{\isasymGamma}}\ {\isacharparenleft}{\kern0pt}\isaconst{gmsJ}\ \isavar{c}\ \isavar{d}{\isacharparenright}{\kern0pt}\ {\isacharparenleft}{\kern0pt}\isaconst{gms{\isacharunderscore}{\kern0pt}subT}\ {\isacharparenleft}{\kern0pt}\isaconst{case{\isacharunderscore}{\kern0pt}nat}\ \isavar{c}\ \isaconst{gmsV}{\isacharparenright}{\kern0pt}\ \isavar{C}{\isacharparenright}{\kern0pt}}%
}%
\SNIP{Hybrids-Paper-Statements:thm:gtm-s-jEq-0}{%
\isakeywordONE{thm}\isamarkupfalse%
\ gtm{\isacharunderscore}{\kern0pt}s{\isacharunderscore}{\kern0pt}jEq%
\isanewline%
}%
\SNIP{Hybrids-Paper-Statements:thm:gtm-s-jEq-1}{%
\isa{{\isasymlbrakk}\isaconst{gtm{\isacharunderscore}{\kern0pt}jEE}\ \isavar{{\isasymGamma}}\ \isavar{c}\ \isavar{e}\ {\isacharparenleft}{\kern0pt}\isaconst{gmsId}\ \isavar{A}\ \isavar{a}\ \isavar{b}{\isacharparenright}{\kern0pt}{\isacharsemicolon}{\kern0pt}\ \isaconst{gtm{\isacharunderscore}{\kern0pt}jEE}\ \isavar{{\isasymGamma}}\ \isavar{d}\ \isavar{f}\ {\isacharparenleft}{\kern0pt}\isaconst{gms{\isacharunderscore}{\kern0pt}subT}\ {\isacharparenleft}{\kern0pt}\isaconst{case{\isacharunderscore}{\kern0pt}nat}\ \isaconst{gmsRefl}\ \isaconst{gmsV}{\isacharparenright}{\kern0pt}\ \isavar{C}{\isacharparenright}{\kern0pt}{\isacharsemicolon}{\kern0pt}\ \isaconst{gtm{\isacharunderscore}{\kern0pt}jT}\ {\isacharparenleft}{\kern0pt}\isaconst{gmsId}\ \isavar{A}\ \isavar{a}\ \isavar{b}\ {\isacharhash}{\kern0pt}\ \isavar{{\isasymGamma}}{\isacharparenright}{\kern0pt}\ \isavar{C}{\isacharsemicolon}{\kern0pt}\ \isaconst{gtm{\isacharunderscore}{\kern0pt}jT}\ \isavar{{\isasymGamma}}\ {\isacharparenleft}{\kern0pt}\isaconst{gms{\isacharunderscore}{\kern0pt}subT}\ {\isacharparenleft}{\kern0pt}\isaconst{case{\isacharunderscore}{\kern0pt}nat}\ \isavar{c}\ \isaconst{gmsV}{\isacharparenright}{\kern0pt}\ \isavar{C}{\isacharparenright}{\kern0pt}{\isasymrbrakk}\ {\isasymLongrightarrow}\ \isaconst{gtm{\isacharunderscore}{\kern0pt}jEE}\ \isavar{{\isasymGamma}}\ {\isacharparenleft}{\kern0pt}\isaconst{gmsJ}\ \isavar{c}\ \isavar{d}{\isacharparenright}{\kern0pt}\ {\isacharparenleft}{\kern0pt}\isaconst{gmsJ}\ \isavar{e}\ \isavar{f}{\isacharparenright}{\kern0pt}\ {\isacharparenleft}{\kern0pt}\isaconst{gms{\isacharunderscore}{\kern0pt}subT}\ {\isacharparenleft}{\kern0pt}\isaconst{case{\isacharunderscore}{\kern0pt}nat}\ \isavar{c}\ \isaconst{gmsV}{\isacharparenright}{\kern0pt}\ \isavar{C}{\isacharparenright}{\kern0pt}}%
}%
\SNIP{Hybrids-Paper-Statements:thm:gtm-s-subEl-0}{%
\isakeywordONE{thm}\isamarkupfalse%
\ gtm{\isacharunderscore}{\kern0pt}s{\isacharunderscore}{\kern0pt}subEl%
\isanewline%
}%
\SNIP{Hybrids-Paper-Statements:thm:gtm-s-subEl-1}{%
\isa{{\isasymlbrakk}\isaconst{gtm{\isacharunderscore}{\kern0pt}jE}\ \isavar{{\isasymGamma}}\ \isavar{a}\ \isavar{A}{\isacharsemicolon}{\kern0pt}\ \isaconst{gtm{\isacharunderscore}{\kern0pt}jE}\ {\isacharparenleft}{\kern0pt}\isavar{A}\ {\isacharhash}{\kern0pt}\ \isavar{{\isasymGamma}}{\isacharparenright}{\kern0pt}\ \isavar{b}\ \isavar{B}{\isacharsemicolon}{\kern0pt}\ \isaconst{gtm{\isacharunderscore}{\kern0pt}jT}\ \isavar{{\isasymGamma}}\ {\isacharparenleft}{\kern0pt}\isaconst{gms{\isacharunderscore}{\kern0pt}subT}\ {\isacharparenleft}{\kern0pt}\isaconst{case{\isacharunderscore}{\kern0pt}nat}\ \isavar{a}\ \isaconst{gmsV}{\isacharparenright}{\kern0pt}\ \isavar{B}{\isacharparenright}{\kern0pt}{\isasymrbrakk}\ {\isasymLongrightarrow}\ \isaconst{gtm{\isacharunderscore}{\kern0pt}jE}\ \isavar{{\isasymGamma}}\ {\isacharparenleft}{\kern0pt}\isaconst{gms{\isacharunderscore}{\kern0pt}subO}\ {\isacharparenleft}{\kern0pt}\isaconst{case{\isacharunderscore}{\kern0pt}nat}\ \isavar{a}\ \isaconst{gmsV}{\isacharparenright}{\kern0pt}\ \isavar{b}{\isacharparenright}{\kern0pt}\ {\isacharparenleft}{\kern0pt}\isaconst{gms{\isacharunderscore}{\kern0pt}subT}\ {\isacharparenleft}{\kern0pt}\isaconst{case{\isacharunderscore}{\kern0pt}nat}\ \isavar{a}\ \isaconst{gmsV}{\isacharparenright}{\kern0pt}\ \isavar{B}{\isacharparenright}{\kern0pt}}%
}%
\SNIP{Hybrids-Paper-Statements:thm:gtm-s-subElEq-0}{%
\isakeywordONE{thm}\isamarkupfalse%
\ gtm{\isacharunderscore}{\kern0pt}s{\isacharunderscore}{\kern0pt}subElEq%
\isanewline%
}%
\SNIP{Hybrids-Paper-Statements:thm:gtm-s-subElEq-1}{%
\isa{{\isasymlbrakk}\isaconst{gtm{\isacharunderscore}{\kern0pt}jEE}\ \isavar{{\isasymGamma}}\ \isavar{a}\ \isavar{c}\ \isavar{A}{\isacharsemicolon}{\kern0pt}\ \isaconst{gtm{\isacharunderscore}{\kern0pt}jEE}\ {\isacharparenleft}{\kern0pt}\isavar{A}\ {\isacharhash}{\kern0pt}\ \isavar{{\isasymGamma}}{\isacharparenright}{\kern0pt}\ \isavar{b}\ \isavar{d}\ \isavar{B}{\isacharsemicolon}{\kern0pt}\ \isaconst{gtm{\isacharunderscore}{\kern0pt}jT}\ \isavar{{\isasymGamma}}\ {\isacharparenleft}{\kern0pt}\isaconst{gms{\isacharunderscore}{\kern0pt}subT}\ {\isacharparenleft}{\kern0pt}\isaconst{case{\isacharunderscore}{\kern0pt}nat}\ \isavar{a}\ \isaconst{gmsV}{\isacharparenright}{\kern0pt}\ \isavar{B}{\isacharparenright}{\kern0pt}{\isasymrbrakk}\ {\isasymLongrightarrow}\ \isaconst{gtm{\isacharunderscore}{\kern0pt}jEE}\ \isavar{{\isasymGamma}}\ {\isacharparenleft}{\kern0pt}\isaconst{gms{\isacharunderscore}{\kern0pt}subO}\ {\isacharparenleft}{\kern0pt}\isaconst{case{\isacharunderscore}{\kern0pt}nat}\ \isavar{a}\ \isaconst{gmsV}{\isacharparenright}{\kern0pt}\ \isavar{b}{\isacharparenright}{\kern0pt}\ {\isacharparenleft}{\kern0pt}\isaconst{gms{\isacharunderscore}{\kern0pt}subO}\ {\isacharparenleft}{\kern0pt}\isaconst{case{\isacharunderscore}{\kern0pt}nat}\ \isavar{c}\ \isaconst{gmsV}{\isacharparenright}{\kern0pt}\ \isavar{d}{\isacharparenright}{\kern0pt}\ {\isacharparenleft}{\kern0pt}\isaconst{gms{\isacharunderscore}{\kern0pt}subT}\ {\isacharparenleft}{\kern0pt}\isaconst{case{\isacharunderscore}{\kern0pt}nat}\ \isavar{a}\ \isaconst{gmsV}{\isacharparenright}{\kern0pt}\ \isavar{B}{\isacharparenright}{\kern0pt}}%
}%
\SNIP{Hybrids-Paper-Statements:thm:gtm-sim-bwd-0}{%
\isakeywordONE{thm}\isamarkupfalse%
\ gtm{\isacharunderscore}{\kern0pt}sim{\isacharunderscore}{\kern0pt}bwd%
\isanewline%
}%
\SNIP{Hybrids-Paper-Statements:thm:gtm-sim-bwd-1}{%
\isa{{\isasymlbrakk}\isaconst{gtm{\isacharunderscore}{\kern0pt}st}\ \isavar{x}\ \isavar{c}{\isacharsemicolon}{\kern0pt}\ \isaconst{gms{\isacharunderscore}{\kern0pt}erO}\ \isavar{a}\ {\isacharequal}{\kern0pt}\ \isavar{x}{\isasymrbrakk}\ {\isasymLongrightarrow}\ {\isasymexists}\isabound{b}{\isachardot}{\kern0pt}\ \isaconst{gtm{\isacharunderscore}{\kern0pt}gst}\ \isavar{a}\ \isabound{b}\ {\isasymand}\ \isaconst{gms{\isacharunderscore}{\kern0pt}erO}\ \isabound{b}\ {\isacharequal}{\kern0pt}\ \isavar{c}}%
}%
\SNIP{Hybrids-Paper-Statements:thm:gtm-sim-fwd-0}{%
\isakeywordONE{thm}\isamarkupfalse%
\ gtm{\isacharunderscore}{\kern0pt}sim{\isacharunderscore}{\kern0pt}fwd%
\isanewline%
}%
\SNIP{Hybrids-Paper-Statements:thm:gtm-sim-fwd-1}{%
\isa{\isaconst{gtm{\isacharunderscore}{\kern0pt}gst}\ \isavar{a}\ \isavar{b}\ {\isasymLongrightarrow}\ \isaconst{gtm{\isacharunderscore}{\kern0pt}st}\ {\isacharparenleft}{\kern0pt}\isaconst{gms{\isacharunderscore}{\kern0pt}erO}\ \isavar{a}{\isacharparenright}{\kern0pt}\ {\isacharparenleft}{\kern0pt}\isaconst{gms{\isacharunderscore}{\kern0pt}erO}\ \isavar{b}{\isacharparenright}{\kern0pt}}%
}%
\SNIP{Hybrids-Paper-Statements:thm:gtm-st-det-0}{%
\isakeywordONE{thm}\isamarkupfalse%
\ gtm{\isacharunderscore}{\kern0pt}st{\isacharunderscore}{\kern0pt}det%
\isanewline%
}%
\SNIP{Hybrids-Paper-Statements:thm:gtm-st-det-1}{%
\isa{{\isasymlbrakk}\isaconst{gtm{\isacharunderscore}{\kern0pt}st}\ \isavar{a}\ \isavar{b}{\isacharsemicolon}{\kern0pt}\ \isaconst{gtm{\isacharunderscore}{\kern0pt}st}\ \isavar{a}\ \isavar{c}{\isasymrbrakk}\ {\isasymLongrightarrow}\ \isavar{b}\ {\isacharequal}{\kern0pt}\ \isavar{c}}%
}%
\SNIP{Hybrids-Paper-Statements:thm:gtm-strict-closed-El-0}{%
\isakeywordONE{thm}\isamarkupfalse%
\ gtm{\isacharunderscore}{\kern0pt}strict{\isacharunderscore}{\kern0pt}closed{\isacharunderscore}{\kern0pt}El%
\isanewline%
}%
\SNIP{Hybrids-Paper-Statements:thm:gtm-strict-closed-El-1}{%
\isa{\isaconst{gms{\isacharunderscore}{\kern0pt}jEl}\ \isaconst{False}\ {\isacharbrackleft}{\kern0pt}{\isacharbrackright}{\kern0pt}\ \isavar{a}\ \isavar{A}\ {\isasymLongrightarrow}\ \isaconst{gtm{\isacharunderscore}{\kern0pt}EL}\ \isavar{A}\ \isaconst{gmsV}\ \isavar{a}\ \isavar{a}}%
}%
\SNIP{Hybrids-Paper-Statements:thm:gtm-strict-closed-ElEq-0}{%
\isakeywordONE{thm}\isamarkupfalse%
\ gtm{\isacharunderscore}{\kern0pt}strict{\isacharunderscore}{\kern0pt}closed{\isacharunderscore}{\kern0pt}ElEq%
\isanewline%
}%
\SNIP{Hybrids-Paper-Statements:thm:gtm-strict-closed-ElEq-1}{%
\isa{\isaconst{gms{\isacharunderscore}{\kern0pt}jElEq}\ \isaconst{False}\ {\isacharbrackleft}{\kern0pt}{\isacharbrackright}{\kern0pt}\ \isavar{a}\ \isavar{b}\ \isavar{A}\ {\isasymLongrightarrow}\ \isaconst{gtm{\isacharunderscore}{\kern0pt}EL}\ \isavar{A}\ \isaconst{gmsV}\ \isavar{a}\ \isavar{b}}%
}%
\SNIP{Hybrids-Paper-Statements:thm:gtm-strict-no-Fin0-0}{%
\isakeywordONE{thm}\isamarkupfalse%
\ gtm{\isacharunderscore}{\kern0pt}strict{\isacharunderscore}{\kern0pt}no{\isacharunderscore}{\kern0pt}Fin{\isadigit{0}}%
\isanewline%
}%
\SNIP{Hybrids-Paper-Statements:thm:gtm-strict-no-Fin0-1}{%
\isa{{\isasymnot}\ \isaconst{gms{\isacharunderscore}{\kern0pt}jEl}\ \isaconst{False}\ {\isacharbrackleft}{\kern0pt}{\isacharbrackright}{\kern0pt}\ \isavar{c}\ {\isacharparenleft}{\kern0pt}\isaconst{gmsFin}\ {\isadigit{0}}{\isacharparenright}{\kern0pt}}%
}%
\SNIP{Hybrids-Paper-Statements:thm:gtm-tgt-0}{%
\isakeywordONE{thm}\isamarkupfalse%
\ gtm{\isacharunderscore}{\kern0pt}tgt%
\isanewline%
}%
\SNIP{Hybrids-Paper-Statements:thm:gtm-tgt-1}{%
\isa{\isaconst{gms{\isacharunderscore}{\kern0pt}tgt}\ \isaconst{gtm{\isacharunderscore}{\kern0pt}jC}\ \isaconst{gtm{\isacharunderscore}{\kern0pt}jT}\ \isaconst{gtm{\isacharunderscore}{\kern0pt}jTE}\ \isaconst{gtm{\isacharunderscore}{\kern0pt}jE}\ \isaconst{gtm{\isacharunderscore}{\kern0pt}jEE}\ {\isacharparenleft}{\kern0pt}{\isacharhash}{\kern0pt}{\isacharparenright}{\kern0pt}\ {\isacharbrackleft}{\kern0pt}{\isacharbrackright}{\kern0pt}\ \isaconst{gms{\isacharunderscore}{\kern0pt}subT}\ \isaconst{gms{\isacharunderscore}{\kern0pt}subO}\ \isaconst{gmsV}}%
}%
\SNIP{Hybrids-Paper-Statements:thm:gtm-transfer-0}{%
\isakeywordONE{thm}\isamarkupfalse%
\ gtm{\isacharunderscore}{\kern0pt}transfer%
\isanewline%
}%
\SNIP{Hybrids-Paper-Statements:thm:gtm-transfer-1}{%
\isa{{\isasymlbrakk}\isaconst{gtm{\isacharunderscore}{\kern0pt}TyOK}\ {\isacharparenleft}{\kern0pt}\isavar{X}\ {\isacharhash}{\kern0pt}\ \isavar{{\isasymDelta}}{\isacharparenright}{\kern0pt}\ \isavar{Z}{\isacharsemicolon}{\kern0pt}\ \isaconst{gtm{\isacharunderscore}{\kern0pt}CR}\ \isavar{{\isasymDelta}}\ \isavar{{\isasymrho}}\ \isavar{{\isasymrho}}{\isacharsemicolon}{\kern0pt}\ \isaconst{gtm{\isacharunderscore}{\kern0pt}TyR}\ \isavar{X}\ \isavar{{\isasymrho}}\ \isavar{X}\ \isavar{{\isasymrho}}{\isacharsemicolon}{\kern0pt}\ \isaconst{gtm{\isacharunderscore}{\kern0pt}EL}\ \isavar{X}\ \isavar{{\isasymrho}}\ \isavar{u}\ \isavar{v}{\isasymrbrakk}\ {\isasymLongrightarrow}\ \isaconst{gtm{\isacharunderscore}{\kern0pt}EL}\ \isavar{Z}\ {\isacharparenleft}{\kern0pt}\isaconst{case{\isacharunderscore}{\kern0pt}nat}\ \isavar{u}\ \isavar{{\isasymrho}}{\isacharparenright}{\kern0pt}\ {\isacharequal}{\kern0pt}\ \isaconst{gtm{\isacharunderscore}{\kern0pt}EL}\ \isavar{Z}\ {\isacharparenleft}{\kern0pt}\isaconst{case{\isacharunderscore}{\kern0pt}nat}\ \isavar{v}\ \isavar{{\isasymrho}}{\isacharparenright}{\kern0pt}}%
}%
\SNIP{Hybrids-Paper-Statements:thm:gzcm-cls-min-0}{%
\isakeywordONE{thm}\isamarkupfalse%
\ gzcm{\isacharunderscore}{\kern0pt}cls{\isacharunderscore}{\kern0pt}min%
\isanewline%
}%
\SNIP{Hybrids-Paper-Statements:thm:gzcm-cls-min-1}{%
\isa{\isaconst{gzcm{\isacharunderscore}{\kern0pt}cls}\ \isavar{mem}\ \isavar{gzv}\ {\isacharparenleft}{\kern0pt}\isaconst{gzcmS}\ \isavar{mem}\ \isavar{gzv}{\isacharparenright}{\kern0pt}\ {\isacharparenleft}{\kern0pt}\isaconst{gzcmR}\ \isavar{mem}\ \isavar{gzv}{\isacharparenright}{\kern0pt}}%
}%
\SNIP{Hybrids-Paper-Statements:thm:gzcm-hf-model1-core-0}{%
\isakeywordONE{thm}\isamarkupfalse%
\ gzcm{\isacharunderscore}{\kern0pt}hf{\isacharunderscore}{\kern0pt}model{\isadigit{1}}{\isacharunderscore}{\kern0pt}core%
\isanewline%
}%
\SNIP{Hybrids-Paper-Statements:thm:gzcm-hf-model1-core-1}{%
\isa{\isaconst{gzcm{\isacharunderscore}{\kern0pt}model{\isadigit{1}}{\isacharunderscore}{\kern0pt}core}\ \isaconst{hmem}\ \isaconst{hemp}\ \isaconst{hpair}\ \isaconst{huni}\ \isaconst{hpow}\ \isaconst{hrep}\ \isaconst{hsep}\ \isavar{momg}\ \isaconst{hch}\ {\isacharparenleft}{\kern0pt}\isaconst{gzf{\isacharunderscore}{\kern0pt}eval{\isachardot}{\kern0pt}gzh}\ \isaconst{hmem}\ \isaconst{hemp}\ \isaconst{hpair}\ \isaconst{huni}\ \isaconst{hpow}\ \isaconst{hrep}\ \isaconst{hsep}\ \isavar{momg}\ \isaconst{hch}{\isacharparenright}{\kern0pt}\ {\isacharparenleft}{\kern0pt}\isaconst{gzf{\isacharunderscore}{\kern0pt}eval{\isachardot}{\kern0pt}gzv}\ \isaconst{hmem}\ \isaconst{hemp}\ \isaconst{hpair}\ \isaconst{huni}\ \isaconst{hpow}\ \isaconst{hrep}\ \isaconst{hsep}\ \isavar{momg}\ \isaconst{hch}{\isacharparenright}{\kern0pt}\ {\isacharparenleft}{\kern0pt}\isaconst{gzcmS}\ \isaconst{hmem}\ {\isacharparenleft}{\kern0pt}\isaconst{gzf{\isacharunderscore}{\kern0pt}eval{\isachardot}{\kern0pt}gzv}\ \isaconst{hmem}\ \isaconst{hemp}\ \isaconst{hpair}\ \isaconst{huni}\ \isaconst{hpow}\ \isaconst{hrep}\ \isaconst{hsep}\ \isavar{momg}\ \isaconst{hch}{\isacharparenright}{\kern0pt}{\isacharparenright}{\kern0pt}\ {\isacharparenleft}{\kern0pt}\isaconst{gzcmR}\ \isaconst{hmem}\ {\isacharparenleft}{\kern0pt}\isaconst{gzf{\isacharunderscore}{\kern0pt}eval{\isachardot}{\kern0pt}gzv}\ \isaconst{hmem}\ \isaconst{hemp}\ \isaconst{hpair}\ \isaconst{huni}\ \isaconst{hpow}\ \isaconst{hrep}\ \isaconst{hsep}\ \isavar{momg}\ \isaconst{hch}{\isacharparenright}{\kern0pt}{\isacharparenright}{\kern0pt}\ {\isacharparenleft}{\kern0pt}\isaconst{gz{\isacharunderscore}{\kern0pt}fp{\isachardot}{\kern0pt}gzcmMotE}\ {\isacharparenleft}{\kern0pt}\isaconst{gzf{\isacharunderscore}{\kern0pt}eval{\isachardot}{\kern0pt}gzh}\ \isaconst{hmem}\ \isaconst{hemp}\ \isaconst{hpair}\ \isaconst{huni}\ \isaconst{hpow}\ \isaconst{hrep}\ \isaconst{hsep}\ \isavar{momg}\ \isaconst{hch}{\isacharparenright}{\kern0pt}\ {\isacharparenleft}{\kern0pt}\isaconst{gzf{\isacharunderscore}{\kern0pt}eval{\isachardot}{\kern0pt}gzv}\ \isaconst{hmem}\ \isaconst{hemp}\ \isaconst{hpair}\ \isaconst{huni}\ \isaconst{hpow}\ \isaconst{hrep}\ \isaconst{hsep}\ \isavar{momg}\ \isaconst{hch}{\isacharparenright}{\kern0pt}{\isacharparenright}{\kern0pt}}%
}%
\SNIP{Hybrids-Paper-Statements:thm:gzcm-set-of-full-0}{%
\isakeywordONE{thm}\isamarkupfalse%
\ gzcm{\isacharunderscore}{\kern0pt}set{\isacharunderscore}{\kern0pt}of{\isacharunderscore}{\kern0pt}full%
\isanewline%
}%
\SNIP{Hybrids-Paper-Statements:thm:gzcm-set-of-full-1}{%
\isa{{\isasymlbrakk}\isaconst{zm{\isacharunderscore}{\kern0pt}base}\ \isavar{mem}{\isacharsemicolon}{\kern0pt}\ \isaconst{zm{\isacharunderscore}{\kern0pt}sep}\ \isavar{mem}\ \isavar{msep}{\isacharsemicolon}{\kern0pt}\ \isaconst{zm{\isacharunderscore}{\kern0pt}rep}\ \isavar{mem}\ \isavar{mrep}{\isacharsemicolon}{\kern0pt}\ \isaconst{zm{\isacharunderscore}{\kern0pt}choice}\ \isavar{mch}{\isasymrbrakk}\ {\isasymLongrightarrow}\ \isaconst{gzcm{\isacharunderscore}{\kern0pt}set}\ \isavar{mem}\ \isavar{mrep}\ \isavar{msep}\ \isavar{mch}\ \isavar{ClsS}\ \isavar{ClsR}}%
}%
\SNIP{Hybrids-Paper-Statements:thm:gzf-entails-re-0}{%
\isakeywordONE{thm}\isamarkupfalse%
\ gzf{\isacharunderscore}{\kern0pt}entails{\isacharunderscore}{\kern0pt}re%
\isanewline%
}%
\SNIP{Hybrids-Paper-Statements:thm:gzf-entails-re-1}{%
\isa{\isaconst{renp}\ {\isacharparenleft}{\kern0pt}{\isasymlambda}\isabound{z}{\isachardot}{\kern0pt}\ \isaconst{prf{\isacharunderscore}{\kern0pt}derives{\isachardot}{\kern0pt}entails}\ {\isacharparenleft}{\kern0pt}\isaconst{rga{\isachardot}{\kern0pt}gzf{\isacharunderscore}{\kern0pt}derives}\ \isavar{gp}{\isacharparenright}{\kern0pt}\ {\isacharparenleft}{\kern0pt}\isaconst{decode}\ {\isacharparenleft}{\kern0pt}\isaconst{cpx}\ \isabound{z}{\isacharparenright}{\kern0pt}{\isacharparenright}{\kern0pt}\ {\isacharparenleft}{\kern0pt}\isaconst{decode}\ {\isacharparenleft}{\kern0pt}\isaconst{cpy}\ \isabound{z}{\isacharparenright}{\kern0pt}{\isacharparenright}{\kern0pt}{\isacharparenright}{\kern0pt}}%
}%
\SNIP{Hybrids-Paper-Statements:thm:gzk-subf-id-on-0}{%
\isakeywordONE{thm}\isamarkupfalse%
\ gzk{\isacharunderscore}{\kern0pt}subf{\isacharunderscore}{\kern0pt}id{\isacharunderscore}{\kern0pt}on%
\isanewline%
}%
\SNIP{Hybrids-Paper-Statements:thm:gzk-subf-id-on-1}{%
\isa{{\isacharparenleft}{\kern0pt}{\isasymAnd}\isabound{i}{\isachardot}{\kern0pt}\ \isaconst{free}\ \isabound{i}\ \isavar{t}\ {\isasymLongrightarrow}\ \isavar{{\isasymsigma}}\ \isabound{i}\ {\isacharequal}{\kern0pt}\ \isaconst{trmVar}\ \isabound{i}{\isacharparenright}{\kern0pt}\ {\isasymLongrightarrow}\ \isavar{{\isasymsigma}}\ {\isasymdownharpoonleft}\ \isavar{t}\ {\isacharequal}{\kern0pt}\ \isavar{t}}%
}%
\SNIP{Hybrids-Paper-Statements:thm:hf-base-0}{%
\isakeywordONE{thm}\isamarkupfalse%
\ hf{\isacharunderscore}{\kern0pt}base%
\isanewline%
}%
\SNIP{Hybrids-Paper-Statements:thm:hf-base-1}{%
\isa{\isaconst{zm{\isacharunderscore}{\kern0pt}base}\ \isaconst{hmem}}%
}%
\SNIP{Hybrids-Paper-Statements:thm:hf-choice-0}{%
\isakeywordONE{thm}\isamarkupfalse%
\ hf{\isacharunderscore}{\kern0pt}choice%
\isanewline%
}%
\SNIP{Hybrids-Paper-Statements:thm:hf-choice-1}{%
\isa{\isaconst{zm{\isacharunderscore}{\kern0pt}choice}\ \isaconst{hch}}%
}%
\SNIP{Hybrids-Paper-Statements:thm:hf-empty-0}{%
\isakeywordONE{thm}\isamarkupfalse%
\ hf{\isacharunderscore}{\kern0pt}empty%
\isanewline%
}%
\SNIP{Hybrids-Paper-Statements:thm:hf-empty-1}{%
\isa{\isaconst{zm{\isacharunderscore}{\kern0pt}empty}\ \isaconst{hmem}\ \isaconst{hemp}}%
}%
\SNIP{Hybrids-Paper-Statements:thm:hf-pair-0}{%
\isakeywordONE{thm}\isamarkupfalse%
\ hf{\isacharunderscore}{\kern0pt}pair%
\isanewline%
}%
\SNIP{Hybrids-Paper-Statements:thm:hf-pair-1}{%
\isa{\isaconst{zm{\isacharunderscore}{\kern0pt}pair}\ \isaconst{hmem}\ \isaconst{hpair}}%
}%
\SNIP{Hybrids-Paper-Statements:thm:hf-pow-0}{%
\isakeywordONE{thm}\isamarkupfalse%
\ hf{\isacharunderscore}{\kern0pt}pow%
\isanewline%
}%
\SNIP{Hybrids-Paper-Statements:thm:hf-pow-1}{%
\isa{\isaconst{zm{\isacharunderscore}{\kern0pt}pow}\ \isaconst{hmem}\ \isaconst{hpow}}%
}%
\SNIP{Hybrids-Paper-Statements:thm:hf-rep-0}{%
\isakeywordONE{thm}\isamarkupfalse%
\ hf{\isacharunderscore}{\kern0pt}rep%
\isanewline%
}%
\SNIP{Hybrids-Paper-Statements:thm:hf-rep-1}{%
\isa{\isaconst{zm{\isacharunderscore}{\kern0pt}rep}\ \isaconst{hmem}\ \isaconst{hrep}}%
}%
\SNIP{Hybrids-Paper-Statements:thm:hf-sep-0}{%
\isakeywordONE{thm}\isamarkupfalse%
\ hf{\isacharunderscore}{\kern0pt}sep%
\isanewline%
}%
\SNIP{Hybrids-Paper-Statements:thm:hf-sep-1}{%
\isa{\isaconst{zm{\isacharunderscore}{\kern0pt}sep}\ \isaconst{hmem}\ \isaconst{hsep}}%
}%
\SNIP{Hybrids-Paper-Statements:thm:hf-union-0}{%
\isakeywordONE{thm}\isamarkupfalse%
\ hf{\isacharunderscore}{\kern0pt}union%
\isanewline%
}%
\SNIP{Hybrids-Paper-Statements:thm:hf-union-1}{%
\isa{\isaconst{zm{\isacharunderscore}{\kern0pt}union}\ \isaconst{hmem}\ \isaconst{huni}}%
}%
\SNIP{Hybrids-Paper-Statements:thm:hf-wmodel-core-0}{%
\isakeywordONE{thm}\isamarkupfalse%
\ hf{\isacharunderscore}{\kern0pt}wmodel{\isacharunderscore}{\kern0pt}core%
\isanewline%
}%
\SNIP{Hybrids-Paper-Statements:thm:hf-wmodel-core-1}{%
\isa{\isaconst{gz{\isacharunderscore}{\kern0pt}wmodel{\isacharunderscore}{\kern0pt}core}\ \isaconst{hmem}\ \isaconst{hemp}\ \isaconst{hpair}\ \isaconst{huni}\ \isaconst{hpow}\ \isaconst{hrep}\ \isaconst{hsep}\ \isavar{momg}\ \isaconst{hch}}%
}%
\SNIP{Hybrids-Paper-Statements:thm:hmem-dec-0}{%
\isakeywordONE{thm}\isamarkupfalse%
\ hmem{\isacharunderscore}{\kern0pt}dec%
\isanewline%
}%
\SNIP{Hybrids-Paper-Statements:thm:hmem-dec-1}{%
\isa{\isaconst{hmem}\ \isavar{x}\ \isavar{y}\ {\isacharequal}{\kern0pt}\ {\isacharparenleft}{\kern0pt}\isavar{x}\ {\isasymin}\ \isaconst{set{\isacharunderscore}{\kern0pt}decode}\ \isavar{y}{\isacharparenright}{\kern0pt}}%
}%
\SNIP{Hybrids-Paper-Statements:thm:n2pr-and-0}{%
\isakeywordONE{thm}\isamarkupfalse%
\ n{\isadigit{2}}pr{\isacharunderscore}{\kern0pt}and%
\isanewline%
}%
\SNIP{Hybrids-Paper-Statements:thm:n2pr-and-1}{%
\isa{{\isasymlbrakk}\isaconst{n{\isadigit{2}}pr}\ {\isacharparenleft}{\kern0pt}{\isasymlambda}\isabound{x}\ \isabound{y}{\isachardot}{\kern0pt}\ {\isasymlbrace}\isavar{a}\ \isabound{x}\ \isabound{y}{\isasymrbrace}{\isacharparenright}{\kern0pt}{\isacharsemicolon}{\kern0pt}\ \isaconst{n{\isadigit{2}}pr}\ {\isacharparenleft}{\kern0pt}{\isasymlambda}\isabound{x}\ \isabound{y}{\isachardot}{\kern0pt}\ {\isasymlbrace}\isavar{b}\ \isabound{x}\ \isabound{y}{\isasymrbrace}{\isacharparenright}{\kern0pt}{\isasymrbrakk}\ {\isasymLongrightarrow}\ \isaconst{n{\isadigit{2}}pr}\ {\isacharparenleft}{\kern0pt}{\isasymlambda}\isabound{x}\ \isabound{y}{\isachardot}{\kern0pt}\ {\isasymlbrace}\isavar{a}\ \isabound{x}\ \isabound{y}\ {\isasymand}\ \isavar{b}\ \isabound{x}\ \isabound{y}{\isasymrbrace}{\isacharparenright}{\kern0pt}}%
}%
\SNIP{Hybrids-Paper-Statements:thm:n2pr-const-0}{%
\isakeywordONE{thm}\isamarkupfalse%
\ n{\isadigit{2}}pr{\isacharunderscore}{\kern0pt}const%
\isanewline%
}%
\SNIP{Hybrids-Paper-Statements:thm:n2pr-const-1}{%
\isa{\isaconst{n{\isadigit{2}}pr}\ {\isacharparenleft}{\kern0pt}{\isasymlambda}\isabound{x}\ \isabound{y}{\isachardot}{\kern0pt}\ \isavar{n}{\isacharparenright}{\kern0pt}}%
}%
\SNIP{Hybrids-Paper-Statements:thm:n2pr-decode-trm-cpyL-0}{%
\isakeywordONE{thm}\isamarkupfalse%
\ n{\isadigit{2}}pr{\isacharunderscore}{\kern0pt}decode{\isacharunderscore}{\kern0pt}trm{\isacharunderscore}{\kern0pt}cpyL%
\isanewline%
}%
\SNIP{Hybrids-Paper-Statements:thm:n2pr-decode-trm-cpyL-1}{%
\isa{\isaconst{n{\isadigit{2}}pr}\ {\isacharparenleft}{\kern0pt}{\isasymlambda}\isabound{x}\ \isabound{y}{\isachardot}{\kern0pt}\ {\isasymlbrace}\isaconst{decode}\ {\isacharparenleft}{\kern0pt}\isaconst{cpy}\ \isabound{x}{\isacharparenright}{\kern0pt}{\isasymrbrace}{\isacharparenright}{\kern0pt}}%
}%
\SNIP{Hybrids-Paper-Statements:thm:n2pr-if-0}{%
\isakeywordONE{thm}\isamarkupfalse%
\ n{\isadigit{2}}pr{\isacharunderscore}{\kern0pt}if%
\isanewline%
}%
\SNIP{Hybrids-Paper-Statements:thm:n2pr-if-1}{%
\isa{{\isasymlbrakk}\isaconst{n{\isadigit{2}}pr}\ {\isacharparenleft}{\kern0pt}{\isasymlambda}\isabound{x}\ \isabound{y}{\isachardot}{\kern0pt}\ {\isasymlbrace}\isavar{c}\ \isabound{x}\ \isabound{y}{\isasymrbrace}{\isacharparenright}{\kern0pt}{\isacharsemicolon}{\kern0pt}\ \isaconst{n{\isadigit{2}}pr}\ \isavar{t}{\isacharsemicolon}{\kern0pt}\ \isaconst{n{\isadigit{2}}pr}\ \isavar{f}{\isasymrbrakk}\ {\isasymLongrightarrow}\ \isaconst{n{\isadigit{2}}pr}\ {\isacharparenleft}{\kern0pt}{\isasymlambda}\isabound{x}\ \isabound{y}{\isachardot}{\kern0pt}\ if\ \isavar{c}\ \isabound{x}\ \isabound{y}\ then\ \isavar{t}\ \isabound{x}\ \isabound{y}\ else\ \isavar{f}\ \isabound{x}\ \isabound{y}{\isacharparenright}{\kern0pt}}%
}%
\SNIP{Hybrids-Paper-Statements:thm:n2pr-or-0}{%
\isakeywordONE{thm}\isamarkupfalse%
\ n{\isadigit{2}}pr{\isacharunderscore}{\kern0pt}or%
\isanewline%
}%
\SNIP{Hybrids-Paper-Statements:thm:n2pr-or-1}{%
\isa{{\isasymlbrakk}\isaconst{n{\isadigit{2}}pr}\ {\isacharparenleft}{\kern0pt}{\isasymlambda}\isabound{x}\ \isabound{y}{\isachardot}{\kern0pt}\ {\isasymlbrace}\isavar{a}\ \isabound{x}\ \isabound{y}{\isasymrbrace}{\isacharparenright}{\kern0pt}{\isacharsemicolon}{\kern0pt}\ \isaconst{n{\isadigit{2}}pr}\ {\isacharparenleft}{\kern0pt}{\isasymlambda}\isabound{x}\ \isabound{y}{\isachardot}{\kern0pt}\ {\isasymlbrace}\isavar{b}\ \isabound{x}\ \isabound{y}{\isasymrbrace}{\isacharparenright}{\kern0pt}{\isasymrbrakk}\ {\isasymLongrightarrow}\ \isaconst{n{\isadigit{2}}pr}\ {\isacharparenleft}{\kern0pt}{\isasymlambda}\isabound{x}\ \isabound{y}{\isachardot}{\kern0pt}\ {\isasymlbrace}\isavar{a}\ \isabound{x}\ \isabound{y}\ {\isasymor}\ \isavar{b}\ \isabound{x}\ \isabound{y}{\isasymrbrace}{\isacharparenright}{\kern0pt}}%
}%
\SNIP{Hybrids-Paper-Statements:thm:n2pr-prf-contains-0}{%
\isakeywordONE{thm}\isamarkupfalse%
\ n{\isadigit{2}}pr{\isacharunderscore}{\kern0pt}prf{\isacharunderscore}{\kern0pt}contains%
\isanewline%
}%
\SNIP{Hybrids-Paper-Statements:thm:n2pr-prf-contains-1}{%
\isa{{\isasymlbrakk}\isaconst{n{\isadigit{2}}pr}\ {\isacharparenleft}{\kern0pt}{\isasymlambda}\isabound{x}\ \isabound{y}{\isachardot}{\kern0pt}\ {\isasymlbrace}\isavar{P}\ \isabound{x}\ \isabound{y}{\isasymrbrace}{\isacharparenright}{\kern0pt}{\isacharsemicolon}{\kern0pt}\ \isaconst{n{\isadigit{2}}pr}\ {\isacharparenleft}{\kern0pt}{\isasymlambda}\isabound{x}\ \isabound{y}{\isachardot}{\kern0pt}\ {\isasymlbrace}\isavar{H}\ \isabound{x}\ \isabound{y}{\isasymrbrace}{\isacharparenright}{\kern0pt}{\isacharsemicolon}{\kern0pt}\ \isaconst{n{\isadigit{2}}pr}\ {\isacharparenleft}{\kern0pt}{\isasymlambda}\isabound{x}\ \isabound{y}{\isachardot}{\kern0pt}\ {\isasymlbrace}\isavar{c}\ \isabound{x}\ \isabound{y}{\isasymrbrace}{\isacharparenright}{\kern0pt}{\isasymrbrakk}\ {\isasymLongrightarrow}\ \isaconst{n{\isadigit{2}}pr}\ {\isacharparenleft}{\kern0pt}{\isasymlambda}\isabound{x}\ \isabound{y}{\isachardot}{\kern0pt}\ {\isasymlbrace}\isavar{P}\ \isabound{x}\ \isabound{y}\ {\isasymC}{\isasymlbrakk}\isavar{H}\ \isabound{x}\ \isabound{y}\ {\isasymturnstile}\ \isavar{c}\ \isabound{x}\ \isabound{y}{\isasymrbrakk}{\isasymrbrace}{\isacharparenright}{\kern0pt}}%
}%
\SNIP{Hybrids-Paper-Statements:thm:renpI-0}{%
\isakeywordONE{thm}\isamarkupfalse%
\ renpI%
\isanewline%
}%
\SNIP{Hybrids-Paper-Statements:thm:renpI-1}{%
\isa{{\isasymlbrakk}\isaconst{n{\isadigit{2}}pr}\ \isavar{sf}{\isacharsemicolon}{\kern0pt}\ \isavar{p}\ {\isacharequal}{\kern0pt}\ \isaconst{sfdomp}\ \isavar{sf}{\isasymrbrakk}\ {\isasymLongrightarrow}\ \isaconst{renp}\ \isavar{p}}%
}%
\SNIP{Hybrids-Paper-Statements:thm:rim-Dc-ren-0}{%
\isakeywordONE{thm}\isamarkupfalse%
\ rim{\isacharunderscore}{\kern0pt}Dc{\isacharunderscore}{\kern0pt}ren%
\isanewline%
}%
\SNIP{Hybrids-Paper-Statements:thm:rim-Dc-ren-1}{%
\isa{\isaconst{strict{\isacharunderscore}{\kern0pt}mono{\isacharunderscore}{\kern0pt}on}\ \isactrlbold {\isasymnat}\ \isavar{s}\ {\isasymLongrightarrow}\ \isaconst{rim{\isacharunderscore}{\kern0pt}Dc}\ {\isacharparenleft}{\kern0pt}\isaconst{gms{\isacharunderscore}{\kern0pt}renT}\ \isavar{s}\ \isavar{X}{\isacharparenright}{\kern0pt}\ {\isacharequal}{\kern0pt}\ \isaconst{rim{\isacharunderscore}{\kern0pt}Dc}\ \isavar{X}}%
}%
\SNIP{Hybrids-Paper-Statements:thm:sat-full-TOT-0}{%
\isakeywordONE{thm}\isamarkupfalse%
\ sat{\isacharunderscore}{\kern0pt}full{\isacharunderscore}{\kern0pt}TOT%
\isanewline%
}%
\SNIP{Hybrids-Paper-Statements:thm:sat-full-TOT-1}{%
\isa{{\isasymlbrakk}\isaconst{wfcW}\ {\isacharparenleft}{\kern0pt}\isaconst{rga{\isachardot}{\kern0pt}wftx}\ \isaconst{gzE}{\isacharparenright}{\kern0pt}\ \isavar{{\isasymGamma}}{\isacharsemicolon}{\kern0pt}\ \isaconst{gzf{\isacharunderscore}{\kern0pt}full{\isacharunderscore}{\kern0pt}ent}\ \isavar{{\isasymGamma}}\ {\isacharparenleft}{\kern0pt}\isaconst{rga{\isachardot}{\kern0pt}trmNat}\ \isavar{c}{\isacharparenright}{\kern0pt}{\isacharsemicolon}{\kern0pt}\ \isaconst{rga{\isachardot}{\kern0pt}wft}\ \isavar{c}{\isacharsemicolon}{\kern0pt}\ \isaconst{gzf{\isacharunderscore}{\kern0pt}full{\isacharunderscore}{\kern0pt}ent}\ \isavar{{\isasymGamma}}\ {\isacharparenleft}{\kern0pt}\isaconst{rga{\isachardot}{\kern0pt}gzS}\ \isavar{e}{\isacharparenright}{\kern0pt}{\isasymrbrakk}\ {\isasymLongrightarrow}\ \isaconst{gzf{\isacharunderscore}{\kern0pt}full{\isacharunderscore}{\kern0pt}ent}\ \isavar{{\isasymGamma}}\ {\isacharparenleft}{\kern0pt}\isaconst{rga{\isachardot}{\kern0pt}trmTypeBool}\ {\isacharparenleft}{\kern0pt}\isaconst{fo{\isacharunderscore}{\kern0pt}struct{\isachardot}{\kern0pt}zsx{\isacharunderscore}{\kern0pt}Sat}\ \isaconst{rga{\isachardot}{\kern0pt}gzAll}\ {\isacharparenleft}{\kern0pt}{\isasymlambda}\isabound{x}\ \isabound{e}{\isachardot}{\kern0pt}\ \isaconst{rga{\isachardot}{\kern0pt}gzPair}\ {\isacharparenleft}{\kern0pt}\isaconst{rga{\isachardot}{\kern0pt}gzPair}\ \isabound{x}\ \isabound{x}{\isacharparenright}{\kern0pt}\ {\isacharparenleft}{\kern0pt}\isaconst{rga{\isachardot}{\kern0pt}gzPair}\ \isabound{x}\ \isabound{e}{\isacharparenright}{\kern0pt}{\isacharparenright}{\kern0pt}\ {\isacharparenleft}{\kern0pt}\isaconst{kur{\isacharunderscore}{\kern0pt}fo{\isachardot}{\kern0pt}zsx{\isacharunderscore}{\kern0pt}At}\ \isaconst{rga{\isachardot}{\kern0pt}gzEq}\ \isaconst{rga{\isachardot}{\kern0pt}gzMem}\ \isaconst{rga{\isachardot}{\kern0pt}gzAll}\ \isaconst{rga{\isachardot}{\kern0pt}gzPair}\ \isaconst{rga{\isachardot}{\kern0pt}gzUni}\ \isaconst{rga{\isachardot}{\kern0pt}gzSep}\ \isaconst{rga{\isachardot}{\kern0pt}gzEmp}\ \isaconst{rga{\isachardot}{\kern0pt}gzRep}{\isacharparenright}{\kern0pt}\ \isavar{c}\ \isavar{e}{\isacharparenright}{\kern0pt}{\isacharparenright}{\kern0pt}}%
}%
\SNIP{Hybrids-Paper-Statements:thm:set-encode-inverse-0}{%
\isakeywordONE{thm}\isamarkupfalse%
\ set{\isacharunderscore}{\kern0pt}encode{\isacharunderscore}{\kern0pt}inverse%
\isanewline%
}%
\SNIP{Hybrids-Paper-Statements:thm:set-encode-inverse-1}{%
\isa{\isaconst{finite}\ \isavar{A}\ {\isasymLongrightarrow}\ \isaconst{set{\isacharunderscore}{\kern0pt}decode}\ {\isacharparenleft}{\kern0pt}\isaconst{set{\isacharunderscore}{\kern0pt}encode}\ \isavar{A}{\isacharparenright}{\kern0pt}\ {\isacharequal}{\kern0pt}\ \isavar{A}}%
}%
\SNIP{Hybrids-Paper-Statements:thm:sfdomp-sfPfJ-gzf-0}{%
\isakeywordONE{thm}\isamarkupfalse%
\ sfdomp{\isacharunderscore}{\kern0pt}sfPfJ{\isacharunderscore}{\kern0pt}gzf%
\isanewline%
}%
\SNIP{Hybrids-Paper-Statements:thm:sfdomp-sfPfJ-gzf-1}{%
\isa{\isaconst{sfdomp}\ {\isacharparenleft}{\kern0pt}\isaconst{sfPfJ{\isacharunderscore}{\kern0pt}gzf}\ \isavar{gp}{\isacharparenright}{\kern0pt}\ \isavar{z}\ {\isacharequal}{\kern0pt}\ \isaconst{prf{\isacharunderscore}{\kern0pt}derives{\isachardot}{\kern0pt}entails}\ {\isacharparenleft}{\kern0pt}\isaconst{rga{\isachardot}{\kern0pt}gzf{\isacharunderscore}{\kern0pt}derives}\ \isavar{gp}{\isacharparenright}{\kern0pt}\ {\isacharparenleft}{\kern0pt}\isaconst{decode}\ {\isacharparenleft}{\kern0pt}\isaconst{cpx}\ \isavar{z}{\isacharparenright}{\kern0pt}{\isacharparenright}{\kern0pt}\ {\isacharparenleft}{\kern0pt}\isaconst{decode}\ {\isacharparenleft}{\kern0pt}\isaconst{cpy}\ \isavar{z}{\isacharparenright}{\kern0pt}{\isacharparenright}{\kern0pt}}%
}%
\SNIP{Hybrids-Paper-Statements:thm:wf-induct-0}{%
\isakeywordONE{thm}\isamarkupfalse%
\ wf{\isacharunderscore}{\kern0pt}induct%
\isanewline%
}%
\SNIP{Hybrids-Paper-Statements:thm:wf-induct-1}{%
\isa{{\isasymlbrakk}\isaconst{wf}\ \isavar{r}{\isacharsemicolon}{\kern0pt}\ {\isasymAnd}\isabound{x}{\isachardot}{\kern0pt}\ {\isasymforall}\isabound{y}{\isachardot}{\kern0pt}\ {\isacharparenleft}{\kern0pt}\isabound{y}{\isacharcomma}{\kern0pt}\ \isabound{x}{\isacharparenright}{\kern0pt}\ {\isasymin}\ \isavar{r}\ {\isasymlongrightarrow}\ \isavar{P}\ \isabound{y}\ {\isasymLongrightarrow}\ \isavar{P}\ \isabound{x}{\isasymrbrakk}\ {\isasymLongrightarrow}\ \isavar{P}\ \isavar{a}}%
}%
\SNIP{Hybrids-Paper-Statements:thm:wf-induct-rule-0}{%
\isakeywordONE{thm}\isamarkupfalse%
\ wf{\isacharunderscore}{\kern0pt}induct{\isacharunderscore}{\kern0pt}rule%
\isanewline%
}%
\SNIP{Hybrids-Paper-Statements:thm:wf-induct-rule-1}{%
\isa{{\isasymlbrakk}\isaconst{wf}\ \isavar{r}{\isacharsemicolon}{\kern0pt}\ {\isasymAnd}\isabound{x}{\isachardot}{\kern0pt}\ {\isacharparenleft}{\kern0pt}{\isasymAnd}\isabound{y}{\isachardot}{\kern0pt}\ {\isacharparenleft}{\kern0pt}\isabound{y}{\isacharcomma}{\kern0pt}\ \isabound{x}{\isacharparenright}{\kern0pt}\ {\isasymin}\ \isavar{r}\ {\isasymLongrightarrow}\ \isavar{P}\ \isabound{y}{\isacharparenright}{\kern0pt}\ {\isasymLongrightarrow}\ \isavar{P}\ \isabound{x}{\isasymrbrakk}\ {\isasymLongrightarrow}\ \isavar{P}\ \isavar{a}}%
}%
\SNIP{Hybrids-Paper-Statements:thm:wf-less-0}{%
\isakeywordONE{thm}\isamarkupfalse%
\ wf{\isacharunderscore}{\kern0pt}less%
\isanewline%
}%
\SNIP{Hybrids-Paper-Statements:thm:wf-less-1}{%
\isa{\isaconst{wf{\isacharunderscore}{\kern0pt}on}\ \isactrlbold {\isasymnat}\ {\isacharbraceleft}{\kern0pt}{\isacharparenleft}{\kern0pt}\isabound{x}{\isacharcomma}{\kern0pt}\ \isabound{y}{\isacharparenright}{\kern0pt}{\isachardot}{\kern0pt}\ \isabound{x}\ {\isacharless}{\kern0pt}\ \isabound{y}{\isacharbraceright}{\kern0pt}}%
}%
\SNIP{Hybrids-Paper-Statements:thm:wf-subset-0}{%
\isakeywordONE{thm}\isamarkupfalse%
\ wf{\isacharunderscore}{\kern0pt}subset%
\isanewline%
}%
\SNIP{Hybrids-Paper-Statements:thm:wf-subset-1}{%
\isa{{\isasymlbrakk}\isaconst{wf}\ \isavar{r}{\isacharsemicolon}{\kern0pt}\ \isavar{p}\ {\isasymsubseteq}\ \isavar{r}{\isasymrbrakk}\ {\isasymLongrightarrow}\ \isaconst{wf}\ \isavar{p}}%
}%
\SNIP{Hybrids-Paper-Statements:thm:zm-ext-of-base-0}{%
\isakeywordONE{thm}\isamarkupfalse%
\ zm{\isacharunderscore}{\kern0pt}ext{\isacharunderscore}{\kern0pt}of{\isacharunderscore}{\kern0pt}base%
\isanewline%
}%
\SNIP{Hybrids-Paper-Statements:thm:zm-ext-of-base-1}{%
\isa{\isaconst{zm{\isacharunderscore}{\kern0pt}base}\ \isavar{mem}\ {\isasymLongrightarrow}\ \isaconst{zm{\isacharunderscore}{\kern0pt}ext}\ \isavar{mem}}%
}%
\SNIP{Hybrids-Paper-Statements:thm:gml-d-eqMorTy-0}{%
\isakeywordONE{thm}\isamarkupfalse%
\ gml{\isacharunderscore}{\kern0pt}d{\isacharunderscore}{\kern0pt}eqMorTy%
\isanewline%
}%
\SNIP{Hybrids-Paper-Statements:thm:gml-d-eqMorTy-1}{%
\isa{{\isasymlbrakk}\isaconst{gml{\isacharunderscore}{\kern0pt}derF}\ \isavar{n}\ {\isacharparenleft}{\kern0pt}\isaconst{JTy}\ \isavar{{\isasymGamma}}\ \isavar{B}{\isacharparenright}{\kern0pt}{\isacharsemicolon}{\kern0pt}\ \isavar{k}\ {\isasymle}\ \isaconst{length}\ \isavar{{\isasymGamma}}{\isacharsemicolon}{\kern0pt}\ \isaconst{gml{\isacharunderscore}{\kern0pt}derF}\ \isavar{n}\ {\isacharparenleft}{\kern0pt}\isaconst{JMor}\ \isavar{{\isasymDelta}}\ {\isacharparenleft}{\kern0pt}{\isasymlambda}\isabound{i}{\isachardot}{\kern0pt}\ \isavar{{\isasymsigma}}\ {\isacharparenleft}{\kern0pt}\isavar{k}\ {\isacharplus}{\kern0pt}\ \isabound{i}{\isacharparenright}{\kern0pt}{\isacharparenright}{\kern0pt}\ {\isacharparenleft}{\kern0pt}\isaconst{drop}\ \isavar{k}\ \isavar{{\isasymGamma}}{\isacharparenright}{\kern0pt}{\isacharparenright}{\kern0pt}{\isacharsemicolon}{\kern0pt}\ {\isasymAnd}\isabound{i}{\isachardot}{\kern0pt}\ \isaconst{Suc}\ \isabound{i}\ {\isacharless}{\kern0pt}\ \isavar{k}\ {\isasymLongrightarrow}\ \isaconst{gml{\isacharunderscore}{\kern0pt}derF}\ \isavar{n}\ {\isacharparenleft}{\kern0pt}\isaconst{JTy}\ {\isacharparenleft}{\kern0pt}\isaconst{drop}\ {\isacharparenleft}{\kern0pt}\isaconst{Suc}\ \isabound{i}{\isacharparenright}{\kern0pt}\ \isavar{{\isasymGamma}}{\isacharparenright}{\kern0pt}\ {\isacharparenleft}{\kern0pt}\isavar{{\isasymGamma}}\ {\isacharbang}{\kern0pt}\ \isabound{i}{\isacharparenright}{\kern0pt}{\isacharparenright}{\kern0pt}{\isacharsemicolon}{\kern0pt}\ {\isasymAnd}\isabound{i}{\isachardot}{\kern0pt}\ \isabound{i}\ {\isacharless}{\kern0pt}\ \isavar{k}\ {\isasymLongrightarrow}\ \isaconst{gml{\isacharunderscore}{\kern0pt}derF}\ \isavar{n}\ {\isacharparenleft}{\kern0pt}\isaconst{JElEq}\ \isavar{{\isasymDelta}}\ {\isacharparenleft}{\kern0pt}\isavar{{\isasymsigma}}\ \isabound{i}{\isacharparenright}{\kern0pt}\ {\isacharparenleft}{\kern0pt}\isavar{{\isasymsigma}{\isacharprime}{\kern0pt}}\ \isabound{i}{\isacharparenright}{\kern0pt}\ {\isacharparenleft}{\kern0pt}\isaconst{gml{\isacharunderscore}{\kern0pt}subT}\ {\isacharparenleft}{\kern0pt}{\isasymlambda}\isabound{j}{\isachardot}{\kern0pt}\ \isavar{{\isasymsigma}}\ {\isacharparenleft}{\kern0pt}\isaconst{Suc}\ {\isacharparenleft}{\kern0pt}\isabound{i}\ {\isacharplus}{\kern0pt}\ \isabound{j}{\isacharparenright}{\kern0pt}{\isacharparenright}{\kern0pt}{\isacharparenright}{\kern0pt}\ {\isacharparenleft}{\kern0pt}\isavar{{\isasymGamma}}\ {\isacharbang}{\kern0pt}\ \isabound{i}{\isacharparenright}{\kern0pt}{\isacharparenright}{\kern0pt}{\isacharparenright}{\kern0pt}{\isacharsemicolon}{\kern0pt}\ {\isasymAnd}\isabound{i}{\isachardot}{\kern0pt}\ \isavar{k}\ {\isasymle}\ \isabound{i}\ {\isasymLongrightarrow}\ \isavar{{\isasymsigma}{\isacharprime}{\kern0pt}}\ \isabound{i}\ {\isacharequal}{\kern0pt}\ \isavar{{\isasymsigma}}\ \isabound{i}{\isasymrbrakk}\ {\isasymLongrightarrow}\ \isaconst{gml{\isacharunderscore}{\kern0pt}derF}\ \isavar{n}\ {\isacharparenleft}{\kern0pt}\isaconst{JTyEq}\ \isavar{{\isasymDelta}}\ {\isacharparenleft}{\kern0pt}\isaconst{gml{\isacharunderscore}{\kern0pt}subT}\ \isavar{{\isasymsigma}}\ \isavar{B}{\isacharparenright}{\kern0pt}\ {\isacharparenleft}{\kern0pt}\isaconst{gml{\isacharunderscore}{\kern0pt}subT}\ \isavar{{\isasymsigma}{\isacharprime}{\kern0pt}}\ \isavar{B}{\isacharparenright}{\kern0pt}{\isacharparenright}{\kern0pt}}%
}%
\SNIP{Hybrids-Paper-Statements:thm:gml-d-eqSubEl-0}{%
\isakeywordONE{thm}\isamarkupfalse%
\ gml{\isacharunderscore}{\kern0pt}d{\isacharunderscore}{\kern0pt}eqSubEl%
\isanewline%
}%
\SNIP{Hybrids-Paper-Statements:thm:gml-d-eqSubEl-1}{%
\isa{{\isasymlbrakk}\isaconst{gml{\isacharunderscore}{\kern0pt}derF}\ \isavar{n}\ {\isacharparenleft}{\kern0pt}\isaconst{JElEq}\ \isavar{{\isasymGamma}}\ \isavar{a}\ \isavar{a{\isacharprime}{\kern0pt}}\ \isavar{A}{\isacharparenright}{\kern0pt}{\isacharsemicolon}{\kern0pt}\ \isaconst{gml{\isacharunderscore}{\kern0pt}derF}\ \isavar{n}\ {\isacharparenleft}{\kern0pt}\isaconst{JEl}\ {\isacharparenleft}{\kern0pt}\isavar{A}\ {\isacharhash}{\kern0pt}\ \isavar{{\isasymGamma}}{\isacharparenright}{\kern0pt}\ \isavar{b}\ \isavar{B}{\isacharparenright}{\kern0pt}{\isasymrbrakk}\ {\isasymLongrightarrow}\ \isaconst{gml{\isacharunderscore}{\kern0pt}derF}\ \isavar{n}\ {\isacharparenleft}{\kern0pt}\isaconst{JElEq}\ \isavar{{\isasymGamma}}\ {\isacharparenleft}{\kern0pt}\isaconst{gml{\isacharunderscore}{\kern0pt}instO}\ \isavar{a}\ \isavar{b}{\isacharparenright}{\kern0pt}\ {\isacharparenleft}{\kern0pt}\isaconst{gml{\isacharunderscore}{\kern0pt}instO}\ \isavar{a{\isacharprime}{\kern0pt}}\ \isavar{b}{\isacharparenright}{\kern0pt}\ {\isacharparenleft}{\kern0pt}\isaconst{gml{\isacharunderscore}{\kern0pt}instT}\ \isavar{a}\ \isavar{B}{\isacharparenright}{\kern0pt}{\isacharparenright}{\kern0pt}}%
}%
\SNIP{Hybrids-Paper-Statements:thm:gml-d-eqSubTy-0}{%
\isakeywordONE{thm}\isamarkupfalse%
\ gml{\isacharunderscore}{\kern0pt}d{\isacharunderscore}{\kern0pt}eqSubTy%
\isanewline%
}%
\SNIP{Hybrids-Paper-Statements:thm:gml-d-eqSubTy-1}{%
\isa{{\isasymlbrakk}\isaconst{gml{\isacharunderscore}{\kern0pt}derF}\ \isavar{n}\ {\isacharparenleft}{\kern0pt}\isaconst{JElEq}\ \isavar{{\isasymGamma}}\ \isavar{a}\ \isavar{a{\isacharprime}{\kern0pt}}\ \isavar{A}{\isacharparenright}{\kern0pt}{\isacharsemicolon}{\kern0pt}\ \isaconst{gml{\isacharunderscore}{\kern0pt}derF}\ \isavar{n}\ {\isacharparenleft}{\kern0pt}\isaconst{JTy}\ {\isacharparenleft}{\kern0pt}\isavar{A}\ {\isacharhash}{\kern0pt}\ \isavar{{\isasymGamma}}{\isacharparenright}{\kern0pt}\ \isavar{B}{\isacharparenright}{\kern0pt}{\isasymrbrakk}\ {\isasymLongrightarrow}\ \isaconst{gml{\isacharunderscore}{\kern0pt}derF}\ \isavar{n}\ {\isacharparenleft}{\kern0pt}\isaconst{JTyEq}\ \isavar{{\isasymGamma}}\ {\isacharparenleft}{\kern0pt}\isaconst{gml{\isacharunderscore}{\kern0pt}instT}\ \isavar{a}\ \isavar{B}{\isacharparenright}{\kern0pt}\ {\isacharparenleft}{\kern0pt}\isaconst{gml{\isacharunderscore}{\kern0pt}instT}\ \isavar{a{\isacharprime}{\kern0pt}}\ \isavar{B}{\isacharparenright}{\kern0pt}{\isacharparenright}{\kern0pt}}%
}%
\SNIP{Hybrids-Paper-Statements:thm:gml-d-morExt-0}{%
\isakeywordONE{thm}\isamarkupfalse%
\ gml{\isacharunderscore}{\kern0pt}d{\isacharunderscore}{\kern0pt}morExt%
\isanewline%
}%
\SNIP{Hybrids-Paper-Statements:thm:gml-d-morExt-1}{%
\isa{{\isasymlbrakk}\isaconst{gml{\isacharunderscore}{\kern0pt}derF}\ \isavar{n}\ {\isacharparenleft}{\kern0pt}\isaconst{JMor}\ \isavar{{\isasymDelta}}\ \isavar{{\isasymsigma}}\ \isavar{{\isasymGamma}}{\isacharparenright}{\kern0pt}{\isacharsemicolon}{\kern0pt}\ \isaconst{gml{\isacharunderscore}{\kern0pt}derF}\ \isavar{n}\ {\isacharparenleft}{\kern0pt}\isaconst{JEl}\ \isavar{{\isasymDelta}}\ \isavar{a}\ {\isacharparenleft}{\kern0pt}\isaconst{gml{\isacharunderscore}{\kern0pt}subT}\ \isavar{{\isasymsigma}}\ \isavar{A}{\isacharparenright}{\kern0pt}{\isacharparenright}{\kern0pt}{\isasymrbrakk}\ {\isasymLongrightarrow}\ \isaconst{gml{\isacharunderscore}{\kern0pt}derF}\ \isavar{n}\ {\isacharparenleft}{\kern0pt}\isaconst{JMor}\ \isavar{{\isasymDelta}}\ {\isacharparenleft}{\kern0pt}\isaconst{case{\isacharunderscore}{\kern0pt}nat}\ \isavar{a}\ \isavar{{\isasymsigma}}{\isacharparenright}{\kern0pt}\ {\isacharparenleft}{\kern0pt}\isavar{A}\ {\isacharhash}{\kern0pt}\ \isavar{{\isasymGamma}}{\isacharparenright}{\kern0pt}{\isacharparenright}{\kern0pt}}%
}%
\SNIP{Hybrids-Paper-Statements:thm:gml-d-morId-0}{%
\isakeywordONE{thm}\isamarkupfalse%
\ gml{\isacharunderscore}{\kern0pt}d{\isacharunderscore}{\kern0pt}morId%
\isanewline%
}%
\SNIP{Hybrids-Paper-Statements:thm:gml-d-morId-1}{%
\isa{\isaconst{gml{\isacharunderscore}{\kern0pt}derF}\ \isavar{n}\ {\isacharparenleft}{\kern0pt}\isaconst{JMor}\ \isavar{{\isasymGamma}}\ \isaconst{gmlV}\ \isavar{{\isasymGamma}}{\isacharparenright}{\kern0pt}}%
}%
\SNIP{Hybrids-Paper-Statements:thm:gml-d-morWk-0}{%
\isakeywordONE{thm}\isamarkupfalse%
\ gml{\isacharunderscore}{\kern0pt}d{\isacharunderscore}{\kern0pt}morWk%
\isanewline%
}%
\SNIP{Hybrids-Paper-Statements:thm:gml-d-morWk-1}{%
\isa{\isaconst{gml{\isacharunderscore}{\kern0pt}derF}\ \isavar{n}\ {\isacharparenleft}{\kern0pt}\isaconst{JTy}\ \isavar{{\isasymDelta}}\ \isavar{B}{\isacharparenright}{\kern0pt}\ {\isasymLongrightarrow}\ \isaconst{gml{\isacharunderscore}{\kern0pt}derF}\ \isavar{n}\ {\isacharparenleft}{\kern0pt}\isaconst{JMor}\ {\isacharparenleft}{\kern0pt}\isavar{B}\ {\isacharhash}{\kern0pt}\ \isavar{{\isasymDelta}}{\isacharparenright}{\kern0pt}\ \isaconst{gml{\isacharunderscore}{\kern0pt}wk}\ \isavar{{\isasymDelta}}{\isacharparenright}{\kern0pt}}%
}%
\SNIP{Hybrids-Paper-Statements:thm:gms-sd-ctxExt-0}{%
\isakeywordONE{thm}\isamarkupfalse%
\ gms{\isacharunderscore}{\kern0pt}sd{\isacharunderscore}{\kern0pt}ctxExt%
\isanewline%
}%
\SNIP{Hybrids-Paper-Statements:thm:gms-sd-ctxExt-1}{%
\isa{{\isasymlbrakk}\isaconst{gms{\isacharunderscore}{\kern0pt}jOk}\ \isavar{u}\ \isavar{{\isasymGamma}}{\isacharsemicolon}{\kern0pt}\ \isaconst{gms{\isacharunderscore}{\kern0pt}jTy}\ \isavar{u}\ \isavar{{\isasymGamma}}\ \isavar{A}{\isasymrbrakk}\ {\isasymLongrightarrow}\ \isaconst{gms{\isacharunderscore}{\kern0pt}jOk}\ \isavar{u}\ {\isacharparenleft}{\kern0pt}\isavar{A}\ {\isacharhash}{\kern0pt}\ \isavar{{\isasymGamma}}{\isacharparenright}{\kern0pt}}%
}%
\SNIP{Hybrids-Paper-Statements:thm:gms-sd-ctxNil-0}{%
\isakeywordONE{thm}\isamarkupfalse%
\ gms{\isacharunderscore}{\kern0pt}sd{\isacharunderscore}{\kern0pt}ctxNil%
\isanewline%
}%
\SNIP{Hybrids-Paper-Statements:thm:gms-sd-ctxNil-1}{%
\isa{\isaconst{gms{\isacharunderscore}{\kern0pt}jOk}\ \isavar{u}\ {\isacharbrackleft}{\kern0pt}{\isacharbrackright}{\kern0pt}}%
}%
\SNIP{Hybrids-Paper-Statements:thm:gms-sd-idRefl-0}{%
\isakeywordONE{thm}\isamarkupfalse%
\ gms{\isacharunderscore}{\kern0pt}sd{\isacharunderscore}{\kern0pt}idRefl%
\isanewline%
}%
\SNIP{Hybrids-Paper-Statements:thm:gms-sd-idRefl-1}{%
\isa{{\isasymlbrakk}\isaconst{gms{\isacharunderscore}{\kern0pt}jEl}\ \isavar{u}\ \isavar{{\isasymGamma}}\ \isavar{c}\ {\isacharparenleft}{\kern0pt}\isaconst{gmsId}\ \isavar{A}\ \isavar{a}\ \isavar{b}{\isacharparenright}{\kern0pt}{\isacharsemicolon}{\kern0pt}\ \isaconst{gms{\isacharunderscore}{\kern0pt}jTy}\ \isavar{u}\ \isavar{{\isasymGamma}}\ \isavar{A}{\isasymrbrakk}\ {\isasymLongrightarrow}\ \isaconst{gms{\isacharunderscore}{\kern0pt}jElEq}\ \isavar{u}\ \isavar{{\isasymGamma}}\ \isavar{a}\ \isavar{b}\ \isavar{A}}%
}%
\SNIP{Hybrids-Paper-Statements:thm:gms-sd-jE-0}{%
\isakeywordONE{thm}\isamarkupfalse%
\ gms{\isacharunderscore}{\kern0pt}sd{\isacharunderscore}{\kern0pt}jE%
\isanewline%
}%
\SNIP{Hybrids-Paper-Statements:thm:gms-sd-jE-1}{%
\isa{{\isasymlbrakk}\isaconst{gms{\isacharunderscore}{\kern0pt}jEl}\ \isavar{u}\ \isavar{{\isasymGamma}}\ \isavar{c}\ {\isacharparenleft}{\kern0pt}\isaconst{gmsId}\ \isavar{A}\ \isavar{a}\ \isavar{b}{\isacharparenright}{\kern0pt}{\isacharsemicolon}{\kern0pt}\ \isaconst{gms{\isacharunderscore}{\kern0pt}jEl}\ \isavar{u}\ \isavar{{\isasymGamma}}\ \isavar{d}\ {\isacharparenleft}{\kern0pt}\isaconst{gms{\isacharunderscore}{\kern0pt}instT}\ \isaconst{gmsRefl}\ \isavar{C}{\isacharparenright}{\kern0pt}{\isacharsemicolon}{\kern0pt}\ \isaconst{gms{\isacharunderscore}{\kern0pt}jTy}\ \isavar{u}\ {\isacharparenleft}{\kern0pt}\isaconst{gmsId}\ \isavar{A}\ \isavar{a}\ \isavar{b}\ {\isacharhash}{\kern0pt}\ \isavar{{\isasymGamma}}{\isacharparenright}{\kern0pt}\ \isavar{C}{\isacharsemicolon}{\kern0pt}\ \isaconst{gms{\isacharunderscore}{\kern0pt}jTy}\ \isavar{u}\ \isavar{{\isasymGamma}}\ {\isacharparenleft}{\kern0pt}\isaconst{gms{\isacharunderscore}{\kern0pt}instT}\ \isavar{c}\ \isavar{C}{\isacharparenright}{\kern0pt}{\isasymrbrakk}\ {\isasymLongrightarrow}\ \isaconst{gms{\isacharunderscore}{\kern0pt}jEl}\ \isavar{u}\ \isavar{{\isasymGamma}}\ {\isacharparenleft}{\kern0pt}\isaconst{gmsJ}\ \isavar{c}\ \isavar{d}{\isacharparenright}{\kern0pt}\ {\isacharparenleft}{\kern0pt}\isaconst{gms{\isacharunderscore}{\kern0pt}instT}\ \isavar{c}\ \isavar{C}{\isacharparenright}{\kern0pt}}%
}%
\SNIP{Hybrids-Paper-Statements:thm:gms-sd-reflI-0}{%
\isakeywordONE{thm}\isamarkupfalse%
\ gms{\isacharunderscore}{\kern0pt}sd{\isacharunderscore}{\kern0pt}reflI%
\isanewline%
}%
\SNIP{Hybrids-Paper-Statements:thm:gms-sd-reflI-1}{%
\isa{{\isasymlbrakk}\isaconst{gms{\isacharunderscore}{\kern0pt}jElEq}\ \isavar{u}\ \isavar{{\isasymGamma}}\ \isavar{a}\ \isavar{b}\ \isavar{A}{\isacharsemicolon}{\kern0pt}\ \isaconst{gms{\isacharunderscore}{\kern0pt}jTy}\ \isavar{u}\ \isavar{{\isasymGamma}}\ {\isacharparenleft}{\kern0pt}\isaconst{gmsId}\ \isavar{A}\ \isavar{a}\ \isavar{b}{\isacharparenright}{\kern0pt}{\isasymrbrakk}\ {\isasymLongrightarrow}\ \isaconst{gms{\isacharunderscore}{\kern0pt}jEl}\ \isavar{u}\ \isavar{{\isasymGamma}}\ \isaconst{gmsRefl}\ {\isacharparenleft}{\kern0pt}\isaconst{gmsId}\ \isavar{A}\ \isavar{a}\ \isavar{b}{\isacharparenright}{\kern0pt}}%
}%
\SNIP{Hybrids-Paper-Statements:thm:gms-sd-subTy-0}{%
\isakeywordONE{thm}\isamarkupfalse%
\ gms{\isacharunderscore}{\kern0pt}sd{\isacharunderscore}{\kern0pt}subTy%
\isanewline%
}%
\SNIP{Hybrids-Paper-Statements:thm:gms-sd-subTy-1}{%
\isa{{\isasymlbrakk}\isaconst{gms{\isacharunderscore}{\kern0pt}jEl}\ \isavar{u}\ \isavar{{\isasymGamma}}\ \isavar{a}\ \isavar{A}{\isacharsemicolon}{\kern0pt}\ \isaconst{gms{\isacharunderscore}{\kern0pt}jTy}\ \isavar{u}\ {\isacharparenleft}{\kern0pt}\isavar{A}\ {\isacharhash}{\kern0pt}\ \isavar{{\isasymGamma}}{\isacharparenright}{\kern0pt}\ \isavar{B}{\isasymrbrakk}\ {\isasymLongrightarrow}\ \isaconst{gms{\isacharunderscore}{\kern0pt}jTy}\ \isavar{u}\ \isavar{{\isasymGamma}}\ {\isacharparenleft}{\kern0pt}\isaconst{gms{\isacharunderscore}{\kern0pt}instT}\ \isavar{a}\ \isavar{B}{\isacharparenright}{\kern0pt}}%
}%
\SNIP{Hybrids-Paper-Statements:thm:gms-sd-subTyEq-0}{%
\isakeywordONE{thm}\isamarkupfalse%
\ gms{\isacharunderscore}{\kern0pt}sd{\isacharunderscore}{\kern0pt}subTyEq%
\isanewline%
}%
\SNIP{Hybrids-Paper-Statements:thm:gms-sd-subTyEq-1}{%
\isa{{\isasymlbrakk}\isaconst{gms{\isacharunderscore}{\kern0pt}jElEq}\ \isavar{u}\ \isavar{{\isasymGamma}}\ \isavar{a}\ \isavar{c}\ \isavar{A}{\isacharsemicolon}{\kern0pt}\ \isaconst{gms{\isacharunderscore}{\kern0pt}jTyEq}\ \isavar{u}\ {\isacharparenleft}{\kern0pt}\isavar{A}\ {\isacharhash}{\kern0pt}\ \isavar{{\isasymGamma}}{\isacharparenright}{\kern0pt}\ \isavar{B}\ \isavar{D}{\isasymrbrakk}\ {\isasymLongrightarrow}\ \isaconst{gms{\isacharunderscore}{\kern0pt}jTyEq}\ \isavar{u}\ \isavar{{\isasymGamma}}\ {\isacharparenleft}{\kern0pt}\isaconst{gms{\isacharunderscore}{\kern0pt}instT}\ \isavar{a}\ \isavar{B}{\isacharparenright}{\kern0pt}\ {\isacharparenleft}{\kern0pt}\isaconst{gms{\isacharunderscore}{\kern0pt}instT}\ \isavar{c}\ \isavar{D}{\isacharparenright}{\kern0pt}}%
}%
\SNIP{Hybrids-Paper-Statements:thm:gmt-sc-sound-0}{%
\isakeywordONE{thm}\isamarkupfalse%
\ gmt{\isacharunderscore}{\kern0pt}sc{\isacharunderscore}{\kern0pt}sound%
\isanewline%
}%
\SNIP{Hybrids-Paper-Statements:thm:gmt-sc-sound-1}{%
\isa{\isaconst{gmt{\isacharunderscore}{\kern0pt}derF}\ \isavar{nb}\ \isavar{F}\ \isavar{J}\ {\isasymLongrightarrow}\ \isaconst{gmt{\isacharunderscore}{\kern0pt}scJ}\ \isavar{nb}\ \isavar{J}}%
}%
\SNIP{Hybrids-Paper-Statements:context:gzcm-lfp-0}{%
\isakeywordONE{context}\isamarkupfalse%
\ gzcm{\isacharunderscore}{\kern0pt}lfp%
}%
\SNIP{Hybrids-Paper-Statements:thm:cE-det-0}{%
\isakeywordONE{thm}\isamarkupfalse%
\ cE{\isacharunderscore}{\kern0pt}det%
\isanewline%
}%
\SNIP{Hybrids-Paper-Statements:thm:cE-det-1}{%
\isa{\isafree{ClsE}\ {\isacharparenleft}{\kern0pt}{\isasymlambda}\isabound{{\isasymrho}}\ \isabound{t}\ \isabound{w}{\isachardot}{\kern0pt}\ \isafree{gzh}\ \isabound{{\isasymrho}}\ \isabound{t}\ \isabound{w}\ {\isasymand}\ {\isacharparenleft}{\kern0pt}{\isasymforall}\isabound{w{\isacharprime}{\kern0pt}}{\isachardot}{\kern0pt}\ \isafree{gzh}\ \isabound{{\isasymrho}}\ \isabound{t}\ \isabound{w{\isacharprime}{\kern0pt}}\ {\isasymlongrightarrow}\ \isabound{w{\isacharprime}{\kern0pt}}\ {\isacharequal}{\kern0pt}\ \isabound{w}{\isacharparenright}{\kern0pt}\ {\isasymand}\ {\isacharparenleft}{\kern0pt}{\isasymforall}\isabound{r}{\isachardot}{\kern0pt}\ {\isasymnot}\ \isafree{gzv}\ \isabound{{\isasymrho}}\ \isabound{t}\ \isabound{r}{\isacharparenright}{\kern0pt}{\isacharparenright}{\kern0pt}\ {\isacharparenleft}{\kern0pt}{\isasymlambda}\isabound{{\isasymrho}}\ \isabound{t}\ \isabound{r}{\isachardot}{\kern0pt}\ \isafree{gzv}\ \isabound{{\isasymrho}}\ \isabound{t}\ \isabound{r}\ {\isasymand}\ {\isacharparenleft}{\kern0pt}{\isasymforall}\isabound{r{\isacharprime}{\kern0pt}}{\isachardot}{\kern0pt}\ \isafree{gzv}\ \isabound{{\isasymrho}}\ \isabound{t}\ \isabound{r{\isacharprime}{\kern0pt}}\ {\isasymlongrightarrow}\ \isabound{r{\isacharprime}{\kern0pt}}\ {\isacharequal}{\kern0pt}\ \isabound{r}{\isacharparenright}{\kern0pt}\ {\isasymand}\ {\isacharparenleft}{\kern0pt}{\isasymforall}\isabound{w}{\isachardot}{\kern0pt}\ {\isasymnot}\ \isafree{gzh}\ \isabound{{\isasymrho}}\ \isabound{t}\ \isabound{w}{\isacharparenright}{\kern0pt}{\isacharparenright}{\kern0pt}}%
}%
\SNIP{Hybrids-Paper-Statements:thm:cE-least-h-0}{%
\isakeywordONE{thm}\isamarkupfalse%
\ cE{\isacharunderscore}{\kern0pt}least{\isacharunderscore}{\kern0pt}h%
\isanewline%
}%
\SNIP{Hybrids-Paper-Statements:thm:cE-least-h-1}{%
\isa{{\isasymlbrakk}\isafree{ClsE}\ \isavar{H}\ \isavar{V}{\isacharsemicolon}{\kern0pt}\ {\isasymAnd}\isabound{{\isasymrho}}\ \isabound{t}\ \isabound{w}{\isachardot}{\kern0pt}\ \isaconst{gzOpH}\ \isavar{H}\ \isavar{V}\ \isabound{{\isasymrho}}\ \isabound{t}\ \isabound{w}\ {\isasymLongrightarrow}\ \isavar{H}\ \isabound{{\isasymrho}}\ \isabound{t}\ \isabound{w}{\isacharsemicolon}{\kern0pt}\ {\isasymAnd}\isabound{{\isasymrho}}\ \isabound{t}\ \isabound{r}{\isachardot}{\kern0pt}\ \isaconst{gzOpV}\ \isavar{H}\ \isavar{V}\ \isabound{{\isasymrho}}\ \isabound{t}\ \isabound{r}\ {\isasymLongrightarrow}\ \isavar{V}\ \isabound{{\isasymrho}}\ \isabound{t}\ \isabound{r}{\isacharsemicolon}{\kern0pt}\ \isafree{gzh}\ \isavar{{\isasymrho}}\ \isavar{t}\ \isavar{w}{\isasymrbrakk}\ {\isasymLongrightarrow}\ \isavar{H}\ \isavar{{\isasymrho}}\ \isavar{t}\ \isavar{w}}%
}%
\SNIP{Hybrids-Paper-Statements:thm:cE-least-v-0}{%
\isakeywordONE{thm}\isamarkupfalse%
\ cE{\isacharunderscore}{\kern0pt}least{\isacharunderscore}{\kern0pt}v%
\isanewline%
}%
\SNIP{Hybrids-Paper-Statements:thm:cE-least-v-1}{%
\isa{{\isasymlbrakk}\isafree{ClsE}\ \isavar{H}\ \isavar{V}{\isacharsemicolon}{\kern0pt}\ {\isasymAnd}\isabound{{\isasymrho}}\ \isabound{t}\ \isabound{w}{\isachardot}{\kern0pt}\ \isaconst{gzOpH}\ \isavar{H}\ \isavar{V}\ \isabound{{\isasymrho}}\ \isabound{t}\ \isabound{w}\ {\isasymLongrightarrow}\ \isavar{H}\ \isabound{{\isasymrho}}\ \isabound{t}\ \isabound{w}{\isacharsemicolon}{\kern0pt}\ {\isasymAnd}\isabound{{\isasymrho}}\ \isabound{t}\ \isabound{r}{\isachardot}{\kern0pt}\ \isaconst{gzOpV}\ \isavar{H}\ \isavar{V}\ \isabound{{\isasymrho}}\ \isabound{t}\ \isabound{r}\ {\isasymLongrightarrow}\ \isavar{V}\ \isabound{{\isasymrho}}\ \isabound{t}\ \isabound{r}{\isacharsemicolon}{\kern0pt}\ \isafree{gzv}\ \isavar{{\isasymrho}}\ \isavar{t}\ \isavar{r}{\isasymrbrakk}\ {\isasymLongrightarrow}\ \isavar{V}\ \isavar{{\isasymrho}}\ \isavar{t}\ \isavar{r}}%
}%
\SNIP{Hybrids-Paper-Statements:thm:cE-slR-0}{%
\isakeywordONE{thm}\isamarkupfalse%
\ cE{\isacharunderscore}{\kern0pt}slR%
\isanewline%
}%
\SNIP{Hybrids-Paper-Statements:thm:cE-slR-1}{%
\isa{\isafree{ClsE}\ {\isacharparenleft}{\kern0pt}{\isasymlambda}\isabound{{\isasymrho}}\ \isabound{t}\ \isabound{w}{\isachardot}{\kern0pt}\ \isafree{gzh}\ \isabound{{\isasymrho}}\ \isabound{t}\ \isabound{w}\ {\isasymand}\ {\isacharparenleft}{\kern0pt}{\isasymforall}\isabound{{\isasymsigma}}\ \isabound{{\isasymrho}{\isadigit{0}}}{\isachardot}{\kern0pt}\ \isaconst{okR}\ \isabound{{\isasymsigma}}\ \isabound{{\isasymrho}{\isadigit{0}}}\ \isabound{{\isasymrho}}\ {\isasymlongrightarrow}\ \isafree{gzh}\ \isabound{{\isasymrho}{\isadigit{0}}}\ {\isacharparenleft}{\kern0pt}\isabound{{\isasymsigma}}\ {\isasymdownharpoonleft}\ \isabound{t}{\isacharparenright}{\kern0pt}\ {\isacharparenleft}{\kern0pt}\isaconst{xsubf}\ \isabound{{\isasymsigma}}\ \isabound{w}{\isacharparenright}{\kern0pt}{\isacharparenright}{\kern0pt}{\isacharparenright}{\kern0pt}\ {\isacharparenleft}{\kern0pt}{\isasymlambda}\isabound{{\isasymrho}}\ \isabound{t}\ \isabound{r}{\isachardot}{\kern0pt}\ \isafree{gzv}\ \isabound{{\isasymrho}}\ \isabound{t}\ \isabound{r}\ {\isasymand}\ {\isacharparenleft}{\kern0pt}{\isasymforall}\isabound{{\isasymsigma}}\ \isabound{{\isasymrho}{\isadigit{0}}}{\isachardot}{\kern0pt}\ \isaconst{okR}\ \isabound{{\isasymsigma}}\ \isabound{{\isasymrho}{\isadigit{0}}}\ \isabound{{\isasymrho}}\ {\isasymlongrightarrow}\ \isafree{gzv}\ \isabound{{\isasymrho}{\isadigit{0}}}\ {\isacharparenleft}{\kern0pt}\isabound{{\isasymsigma}}\ {\isasymdownharpoonleft}\ \isabound{t}{\isacharparenright}{\kern0pt}\ \isabound{r}{\isacharparenright}{\kern0pt}{\isacharparenright}{\kern0pt}}%
}%
\SNIP{Hybrids-Paper-Statements:thm:cE-slV-0}{%
\isakeywordONE{thm}\isamarkupfalse%
\ cE{\isacharunderscore}{\kern0pt}slV%
\isanewline%
}%
\SNIP{Hybrids-Paper-Statements:thm:cE-slV-1}{%
\isa{\isafree{ClsE}\ {\isacharparenleft}{\kern0pt}{\isasymlambda}\isabound{{\isasymrho}}\ \isabound{t}\ \isabound{w}{\isachardot}{\kern0pt}\ \isafree{gzh}\ \isabound{{\isasymrho}}\ \isabound{t}\ \isabound{w}\ {\isasymand}\ {\isacharparenleft}{\kern0pt}{\isasymforall}\isabound{{\isasymsigma}}\ \isabound{{\isasymrho}{\isadigit{0}}}{\isachardot}{\kern0pt}\ \isaconst{okV}\ \isabound{{\isasymsigma}}\ \isabound{{\isasymrho}{\isadigit{0}}}\ \isabound{{\isasymrho}}\ {\isasymlongrightarrow}\ \isafree{gzh}\ \isabound{{\isasymrho}{\isadigit{0}}}\ {\isacharparenleft}{\kern0pt}\isabound{{\isasymsigma}}\ {\isasymdownharpoonleft}\ \isabound{t}{\isacharparenright}{\kern0pt}\ {\isacharparenleft}{\kern0pt}\isaconst{xsubf}\ \isabound{{\isasymsigma}}\ \isabound{w}{\isacharparenright}{\kern0pt}{\isacharparenright}{\kern0pt}{\isacharparenright}{\kern0pt}\ {\isacharparenleft}{\kern0pt}{\isasymlambda}\isabound{{\isasymrho}}\ \isabound{t}\ \isabound{r}{\isachardot}{\kern0pt}\ \isafree{gzv}\ \isabound{{\isasymrho}}\ \isabound{t}\ \isabound{r}\ {\isasymand}\ {\isacharparenleft}{\kern0pt}{\isasymforall}\isabound{{\isasymsigma}}\ \isabound{{\isasymrho}{\isadigit{0}}}{\isachardot}{\kern0pt}\ \isaconst{okV}\ \isabound{{\isasymsigma}}\ \isabound{{\isasymrho}{\isadigit{0}}}\ \isabound{{\isasymrho}}\ {\isasymlongrightarrow}\ \isafree{gzv}\ \isabound{{\isasymrho}{\isadigit{0}}}\ {\isacharparenleft}{\kern0pt}\isabound{{\isasymsigma}}\ {\isasymdownharpoonleft}\ \isabound{t}{\isacharparenright}{\kern0pt}\ \isabound{r}{\isacharparenright}{\kern0pt}{\isacharparenright}{\kern0pt}}%
}%
\SNIP{Hybrids-Paper-Statements:thm:cE-slout-0}{%
\isakeywordONE{thm}\isamarkupfalse%
\ cE{\isacharunderscore}{\kern0pt}slout%
\isanewline%
}%
\SNIP{Hybrids-Paper-Statements:thm:cE-slout-1}{%
\isa{\isafree{ClsE}\ {\isacharparenleft}{\kern0pt}{\isasymlambda}\isabound{{\isasymrho}}\ \isabound{t}\ \isabound{w}{\isachardot}{\kern0pt}\ \isafree{gzh}\ \isabound{{\isasymrho}}\ \isabound{t}\ \isabound{w}\ {\isasymand}\ \isaconst{slHn}\ \isabound{{\isasymrho}}\ \isabound{t}\ \isabound{w}{\isacharparenright}{\kern0pt}\ {\isacharparenleft}{\kern0pt}{\isasymlambda}\isabound{{\isasymrho}}\ \isabound{t}\ \isabound{r}{\isachardot}{\kern0pt}\ \isafree{gzv}\ \isabound{{\isasymrho}}\ \isabound{t}\ \isabound{r}\ {\isasymand}\ \isaconst{slVn}\ \isabound{{\isasymrho}}\ \isabound{t}\ \isabound{r}{\isacharparenright}{\kern0pt}}%
}%
\SNIP{Hybrids-Paper-Statements:thm:cm-SL-0}{%
\isakeywordONE{thm}\isamarkupfalse%
\ cm{\isacharunderscore}{\kern0pt}SL%
\isanewline%
}%
\SNIP{Hybrids-Paper-Statements:thm:cm-SL-1}{%
\isa{\isaconst{okV}\ \isavar{{\isasymsigma}}\ \isavar{{\isasymrho}{\isadigit{0}}{\isachardot}{\kern0pt}{\isadigit{0}}}\ \isavar{{\isasymrho}}\ {\isasymLongrightarrow}\ \isafree{gzv}\ \isavar{{\isasymrho}{\isadigit{0}}{\isachardot}{\kern0pt}{\isadigit{0}}}\ {\isacharparenleft}{\kern0pt}\isavar{{\isasymsigma}}\ {\isasymdownharpoonleft}\ \isavar{t}{\isacharparenright}{\kern0pt}\ \isavar{r}\ {\isacharequal}{\kern0pt}\ \isafree{gzv}\ \isavar{{\isasymrho}}\ \isavar{t}\ \isavar{r}}%
}%
\SNIP{Hybrids-Paper-Statements:thm:cm-det-excl-0}{%
\isakeywordONE{thm}\isamarkupfalse%
\ cm{\isacharunderscore}{\kern0pt}det{\isacharunderscore}{\kern0pt}excl%
\isanewline%
}%
\SNIP{Hybrids-Paper-Statements:thm:cm-det-excl-1}{%
\isa{\isafree{gzh}\ \isavar{{\isasymrho}}\ \isavar{t}\ \isavar{w}\ {\isasymLongrightarrow}\ {\isacharparenleft}{\kern0pt}{\isasymforall}\isabound{w{\isacharprime}{\kern0pt}}{\isachardot}{\kern0pt}\ \isafree{gzh}\ \isavar{{\isasymrho}}\ \isavar{t}\ \isabound{w{\isacharprime}{\kern0pt}}\ {\isasymlongrightarrow}\ \isabound{w{\isacharprime}{\kern0pt}}\ {\isacharequal}{\kern0pt}\ \isavar{w}{\isacharparenright}{\kern0pt}\ {\isasymand}\ {\isacharparenleft}{\kern0pt}{\isasymforall}\isabound{r}{\isachardot}{\kern0pt}\ {\isasymnot}\ \isafree{gzv}\ \isavar{{\isasymrho}}\ \isavar{t}\ \isabound{r}{\isacharparenright}{\kern0pt}\isasep\isanewline%
}%
\SNIP{Hybrids-Paper-Statements:thm:cm-det-excl-2}{%
\isafree{gzv}\ \isavar{{\isasymrho}}\ \isavar{t}\ \isavar{r}\ {\isasymLongrightarrow}\ {\isacharparenleft}{\kern0pt}{\isasymforall}\isabound{r{\isacharprime}{\kern0pt}}{\isachardot}{\kern0pt}\ \isafree{gzv}\ \isavar{{\isasymrho}}\ \isavar{t}\ \isabound{r{\isacharprime}{\kern0pt}}\ {\isasymlongrightarrow}\ \isabound{r{\isacharprime}{\kern0pt}}\ {\isacharequal}{\kern0pt}\ \isavar{r}{\isacharparenright}{\kern0pt}\ {\isasymand}\ {\isacharparenleft}{\kern0pt}{\isasymforall}\isabound{w}{\isachardot}{\kern0pt}\ {\isasymnot}\ \isafree{gzh}\ \isavar{{\isasymrho}}\ \isavar{t}\ \isabound{w}{\isacharparenright}{\kern0pt}}%
}%
\SNIP{Hybrids-Paper-Statements:thm:gzcm-evalA-0}{%
\isakeywordONE{thm}\isamarkupfalse%
\ gzcm{\isacharunderscore}{\kern0pt}evalA%
\isanewline%
}%
\SNIP{Hybrids-Paper-Statements:thm:gzcm-evalA-1}{%
\isa{\isaconst{gzf{\isacharunderscore}{\kern0pt}evalA}\ \isafree{mem}\ \isafree{memp}\ \isafree{mpair}\ \isafree{muni}\ \isafree{mpow}\ \isafree{mrep}\ \isafree{msep}\ \isafree{momg}\ \isafree{mch}\ \isafree{gzh}\ \isafree{gzv}}%
}%
\SNIP{Hybrids-Paper-Statements:context:gzcm-cls-0}{%
\isakeywordONE{context}\isamarkupfalse%
\ gzcm{\isacharunderscore}{\kern0pt}cls%
}%
\SNIP{Hybrids-Paper-Statements:thm:cR-and-0}{%
\isakeywordONE{thm}\isamarkupfalse%
\ cR{\isacharunderscore}{\kern0pt}and%
\isanewline%
}%
\SNIP{Hybrids-Paper-Statements:thm:cR-and-1}{%
\isa{{\isasymlbrakk}\isafree{ClsR}\ \isavar{R{\isadigit{1}}{\isachardot}{\kern0pt}{\isadigit{0}}}{\isacharsemicolon}{\kern0pt}\ \isafree{ClsR}\ \isavar{R{\isadigit{2}}{\isachardot}{\kern0pt}{\isadigit{0}}}{\isasymrbrakk}\ {\isasymLongrightarrow}\ \isafree{ClsR}\ {\isacharparenleft}{\kern0pt}{\isasymlambda}\isabound{x}\ \isabound{z}{\isachardot}{\kern0pt}\ \isavar{R{\isadigit{1}}{\isachardot}{\kern0pt}{\isadigit{0}}}\ \isabound{x}\ \isabound{z}\ {\isasymand}\ \isavar{R{\isadigit{2}}{\isachardot}{\kern0pt}{\isadigit{0}}}\ \isabound{x}\ \isabound{z}{\isacharparenright}{\kern0pt}}%
}%
\SNIP{Hybrids-Paper-Statements:thm:cR-eq-0}{%
\isakeywordONE{thm}\isamarkupfalse%
\ cR{\isacharunderscore}{\kern0pt}eq%
\isanewline%
}%
\SNIP{Hybrids-Paper-Statements:thm:cR-eq-1}{%
\isa{\isafree{ClsR}\ {\isacharparenleft}{\kern0pt}{\isasymlambda}\isabound{x}\ \isabound{z}{\isachardot}{\kern0pt}\ \isabound{z}\ {\isacharequal}{\kern0pt}\ \isabound{x}{\isacharparenright}{\kern0pt}}%
}%
\SNIP{Hybrids-Paper-Statements:thm:cR-mem-0}{%
\isakeywordONE{thm}\isamarkupfalse%
\ cR{\isacharunderscore}{\kern0pt}mem%
\isanewline%
}%
\SNIP{Hybrids-Paper-Statements:thm:cR-mem-1}{%
\isa{\isafree{ClsR}\ {\isacharparenleft}{\kern0pt}{\isasymlambda}\isabound{x}\ \isabound{z}{\isachardot}{\kern0pt}\ \isafree{mem}\ \isabound{x}\ \isavar{A}{\isacharparenright}{\kern0pt}}%
}%
\SNIP{Hybrids-Paper-Statements:thm:cR-not-0}{%
\isakeywordONE{thm}\isamarkupfalse%
\ cR{\isacharunderscore}{\kern0pt}not%
\isanewline%
}%
\SNIP{Hybrids-Paper-Statements:thm:cR-not-1}{%
\isa{\isafree{ClsR}\ \isavar{R{\isadigit{1}}{\isachardot}{\kern0pt}{\isadigit{0}}}\ {\isasymLongrightarrow}\ \isafree{ClsR}\ {\isacharparenleft}{\kern0pt}{\isasymlambda}\isabound{x}\ \isabound{z}{\isachardot}{\kern0pt}\ {\isasymnot}\ \isavar{R{\isadigit{1}}{\isachardot}{\kern0pt}{\isadigit{0}}}\ \isabound{x}\ \isabound{z}{\isacharparenright}{\kern0pt}}%
}%
\SNIP{Hybrids-Paper-Statements:thm:cR-or-0}{%
\isakeywordONE{thm}\isamarkupfalse%
\ cR{\isacharunderscore}{\kern0pt}or%
\isanewline%
}%
\SNIP{Hybrids-Paper-Statements:thm:cR-or-1}{%
\isa{{\isasymlbrakk}\isafree{ClsR}\ \isavar{P}{\isacharsemicolon}{\kern0pt}\ \isafree{ClsR}\ \isavar{Q}{\isasymrbrakk}\ {\isasymLongrightarrow}\ \isafree{ClsR}\ {\isacharparenleft}{\kern0pt}{\isasymlambda}\isabound{x}\ \isabound{z}{\isachardot}{\kern0pt}\ \isavar{P}\ \isabound{x}\ \isabound{z}\ {\isasymor}\ \isavar{Q}\ \isabound{x}\ \isabound{z}{\isacharparenright}{\kern0pt}}%
}%
\SNIP{Hybrids-Paper-Statements:thm:cR-sec0-0}{%
\isakeywordONE{thm}\isamarkupfalse%
\ cR{\isacharunderscore}{\kern0pt}sec{\isadigit{0}}%
\isanewline%
}%
\SNIP{Hybrids-Paper-Statements:thm:cR-sec0-1}{%
\isa{\isafree{ClsR}\ {\isacharparenleft}{\kern0pt}{\isasymlambda}\isabound{x}\ \isabound{z}{\isachardot}{\kern0pt}\ \isafree{gzv}\ {\isacharparenleft}{\kern0pt}\isaconst{case{\isacharunderscore}{\kern0pt}nat}\ {\isacharparenleft}{\kern0pt}\isaconst{VS}\ \isabound{x}{\isacharparenright}{\kern0pt}\ \isavar{{\isasymrho}}{\isacharparenright}{\kern0pt}\ \isavar{t}\ {\isacharparenleft}{\kern0pt}\isaconst{VS}\ \isabound{z}{\isacharparenright}{\kern0pt}{\isacharparenright}{\kern0pt}}%
}%
\SNIP{Hybrids-Paper-Statements:thm:cS-and-0}{%
\isakeywordONE{thm}\isamarkupfalse%
\ cS{\isacharunderscore}{\kern0pt}and%
\isanewline%
}%
\SNIP{Hybrids-Paper-Statements:thm:cS-and-1}{%
\isa{{\isasymlbrakk}\isafree{ClsS}\ \isavar{P}{\isacharsemicolon}{\kern0pt}\ \isafree{ClsS}\ \isavar{Q}{\isasymrbrakk}\ {\isasymLongrightarrow}\ \isafree{ClsS}\ {\isacharparenleft}{\kern0pt}{\isasymlambda}\isabound{x}{\isachardot}{\kern0pt}\ \isavar{P}\ \isabound{x}\ {\isasymand}\ \isavar{Q}\ \isabound{x}{\isacharparenright}{\kern0pt}}%
}%
\SNIP{Hybrids-Paper-Statements:thm:cS-mem-0}{%
\isakeywordONE{thm}\isamarkupfalse%
\ cS{\isacharunderscore}{\kern0pt}mem%
\isanewline%
}%
\SNIP{Hybrids-Paper-Statements:thm:cS-mem-1}{%
\isa{\isafree{ClsS}\ {\isacharparenleft}{\kern0pt}{\isasymlambda}\isabound{x}{\isachardot}{\kern0pt}\ \isafree{mem}\ \isabound{x}\ \isavar{A}{\isacharparenright}{\kern0pt}}%
}%
\SNIP{Hybrids-Paper-Statements:thm:cS-sec0-0}{%
\isakeywordONE{thm}\isamarkupfalse%
\ cS{\isacharunderscore}{\kern0pt}sec{\isadigit{0}}%
\isanewline%
}%
\SNIP{Hybrids-Paper-Statements:thm:cS-sec0-1}{%
\isa{\isafree{ClsS}\ {\isacharparenleft}{\kern0pt}{\isasymlambda}\isabound{x}{\isachardot}{\kern0pt}\ \isafree{gzv}\ {\isacharparenleft}{\kern0pt}\isaconst{case{\isacharunderscore}{\kern0pt}nat}\ {\isacharparenleft}{\kern0pt}\isaconst{VS}\ \isabound{x}{\isacharparenright}{\kern0pt}\ \isavar{{\isasymrho}}{\isacharparenright}{\kern0pt}\ \isavar{t}\ \isavar{r}{\isacharparenright}{\kern0pt}}%
}%
\SNIP{Hybrids-Paper-Statements:thm:cS-secU-0}{%
\isakeywordONE{thm}\isamarkupfalse%
\ cS{\isacharunderscore}{\kern0pt}secU%
\isanewline%
}%
\SNIP{Hybrids-Paper-Statements:thm:cS-secU-1}{%
\isa{\isafree{ClsS}\ {\isacharparenleft}{\kern0pt}{\isasymlambda}\isabound{x}{\isachardot}{\kern0pt}\ \isafree{gzv}\ {\isacharparenleft}{\kern0pt}\isavar{{\isasymrho}}{\isacharparenleft}{\kern0pt}\isavar{k}\ {\isacharcolon}{\kern0pt}{\isacharequal}{\kern0pt}\ \isaconst{VS}\ \isabound{x}{\isacharparenright}{\kern0pt}{\isacharparenright}{\kern0pt}\ \isavar{t}\ \isavar{r}{\isacharparenright}{\kern0pt}}%
}%
\SNIP{Hybrids-Paper-Statements:context:gzcm-set-0}{%
\isakeywordONE{context}\isamarkupfalse%
\ gzcm{\isacharunderscore}{\kern0pt}set%
}%
\SNIP{Hybrids-Paper-Statements:thm:cl-ch-0}{%
\isakeywordONE{thm}\isamarkupfalse%
\ cl{\isacharunderscore}{\kern0pt}ch%
\isanewline%
}%
\SNIP{Hybrids-Paper-Statements:thm:cl-ch-1}{%
\isa{{\isasymlbrakk}\isafree{ClsS}\ \isavar{P}{\isacharsemicolon}{\kern0pt}\ \isavar{P}\ \isavar{x}{\isasymrbrakk}\ {\isasymLongrightarrow}\ \isavar{P}\ {\isacharparenleft}{\kern0pt}\isafree{mch}\ \isavar{P}{\isacharparenright}{\kern0pt}}%
}%
\SNIP{Hybrids-Paper-Statements:thm:cl-ind-0}{%
\isakeywordONE{thm}\isamarkupfalse%
\ cl{\isacharunderscore}{\kern0pt}ind%
\isanewline%
}%
\SNIP{Hybrids-Paper-Statements:thm:cl-ind-1}{%
\isa{{\isasymlbrakk}\isafree{ClsS}\ \isavar{P}{\isacharsemicolon}{\kern0pt}\ {\isasymAnd}\isabound{x}{\isachardot}{\kern0pt}\ {\isacharparenleft}{\kern0pt}{\isasymAnd}\isabound{y}{\isachardot}{\kern0pt}\ \isafree{mem}\ \isabound{y}\ \isabound{x}\ {\isasymLongrightarrow}\ \isavar{P}\ \isabound{y}{\isacharparenright}{\kern0pt}\ {\isasymLongrightarrow}\ \isavar{P}\ \isabound{x}{\isasymrbrakk}\ {\isasymLongrightarrow}\ \isavar{P}\ \isavar{x}}%
}%
\SNIP{Hybrids-Paper-Statements:thm:cl-rep-0}{%
\isakeywordONE{thm}\isamarkupfalse%
\ cl{\isacharunderscore}{\kern0pt}rep%
\isanewline%
}%
\SNIP{Hybrids-Paper-Statements:thm:cl-rep-1}{%
\isa{\isafree{ClsR}\ {\isacharparenleft}{\kern0pt}{\isasymlambda}\isabound{x}\ \isabound{z}{\isachardot}{\kern0pt}\ \isabound{z}\ {\isacharequal}{\kern0pt}\ \isavar{F}\ \isabound{x}{\isacharparenright}{\kern0pt}\ {\isasymLongrightarrow}\ \isafree{mem}\ \isavar{z}\ {\isacharparenleft}{\kern0pt}\isafree{mrep}\ \isavar{A}\ \isavar{F}{\isacharparenright}{\kern0pt}\ {\isacharequal}{\kern0pt}\ {\isacharparenleft}{\kern0pt}{\isasymexists}\isabound{u}{\isachardot}{\kern0pt}\ \isafree{mem}\ \isabound{u}\ \isavar{A}\ {\isasymand}\ \isavar{z}\ {\isacharequal}{\kern0pt}\ \isavar{F}\ \isabound{u}{\isacharparenright}{\kern0pt}}%
}%
\SNIP{Hybrids-Paper-Statements:thm:cl-sep-0}{%
\isakeywordONE{thm}\isamarkupfalse%
\ cl{\isacharunderscore}{\kern0pt}sep%
\isanewline%
}%
\SNIP{Hybrids-Paper-Statements:thm:cl-sep-1}{%
\isa{\isafree{ClsS}\ \isavar{P}\ {\isasymLongrightarrow}\ \isafree{mem}\ \isavar{z}\ {\isacharparenleft}{\kern0pt}\isafree{msep}\ \isavar{A}\ \isavar{P}{\isacharparenright}{\kern0pt}\ {\isacharequal}{\kern0pt}\ {\isacharparenleft}{\kern0pt}\isafree{mem}\ \isavar{z}\ \isavar{A}\ {\isasymand}\ \isavar{P}\ \isavar{z}{\isacharparenright}{\kern0pt}}%
}%
\SNIP{Hybrids-Paper-Statements:context:gzcm-model2-core-0}{%
\isakeywordONE{context}\isamarkupfalse%
\ gzcm{\isacharunderscore}{\kern0pt}model{\isadigit{2}}{\isacharunderscore}{\kern0pt}core%
}%
\SNIP{Hybrids-Paper-Statements:thm:cls-SepP-0}{%
\isakeywordONE{thm}\isamarkupfalse%
\ cls{\isacharunderscore}{\kern0pt}SepP%
\isanewline%
}%
\SNIP{Hybrids-Paper-Statements:thm:cls-SepP-1}{%
\isa{\isafree{ClsS}\ {\isacharparenleft}{\kern0pt}\isaconst{gzSepP}\ \isavar{{\isasymrho}}\ \isavar{A}\ \isavar{f}{\isacharparenright}{\kern0pt}}%
}%
\SNIP{Hybrids-Paper-Statements:thm:gzcm-fpmodel-core-0}{%
\isakeywordONE{thm}\isamarkupfalse%
\ gzcm{\isacharunderscore}{\kern0pt}fpmodel{\isacharunderscore}{\kern0pt}core%
\isanewline%
}%
\SNIP{Hybrids-Paper-Statements:thm:gzcm-fpmodel-core-1}{%
\isa{\isaconst{gz{\isacharunderscore}{\kern0pt}fpmodel{\isacharunderscore}{\kern0pt}core}\ \isafree{mem}\ \isafree{memp}\ \isafree{mpair}\ \isafree{muni}\ \isafree{mpow}\ \isafree{mrep}\ \isafree{msep}\ \isafree{momg}\ \isafree{mch}\ \isafree{gzh}\ \isafree{gzv}}%
}%
\SNIP{Hybrids-Paper-Statements:thm:gzcm-w-ch-0}{%
\isakeywordONE{thm}\isamarkupfalse%
\ gzcm{\isacharunderscore}{\kern0pt}w{\isacharunderscore}{\kern0pt}ch%
\isanewline%
}%
\SNIP{Hybrids-Paper-Statements:thm:gzcm-w-ch-1}{%
\isa{\isaconst{gzw{\isacharunderscore}{\kern0pt}chA}\ \isafree{mem}\ \isafree{memp}\ \isafree{mpair}\ \isafree{muni}\ \isafree{mpow}\ \isafree{mrep}\ \isafree{msep}\ \isafree{momg}\ \isafree{mch}\ \isafree{gzh}\ \isafree{gzv}}%
}%
\SNIP{Hybrids-Paper-Statements:thm:gzcm-w-ind-0}{%
\isakeywordONE{thm}\isamarkupfalse%
\ gzcm{\isacharunderscore}{\kern0pt}w{\isacharunderscore}{\kern0pt}ind%
\isanewline%
}%
\SNIP{Hybrids-Paper-Statements:thm:gzcm-w-ind-1}{%
\isa{\isaconst{gzw{\isacharunderscore}{\kern0pt}foundA}\ \isafree{mem}\ \isafree{memp}\ \isafree{mpair}\ \isafree{muni}\ \isafree{mpow}\ \isafree{mrep}\ \isafree{msep}\ \isafree{momg}\ \isafree{mch}\ \isafree{gzh}\ \isafree{gzv}}%
}%
\SNIP{Hybrids-Paper-Statements:thm:gzcm-w-ind-dec-0}{%
\isakeywordONE{thm}\isamarkupfalse%
\ gzcm{\isacharunderscore}{\kern0pt}w{\isacharunderscore}{\kern0pt}ind{\isacharunderscore}{\kern0pt}dec%
\isanewline%
}%
\SNIP{Hybrids-Paper-Statements:thm:gzcm-w-ind-dec-1}{%
\isa{\isaconst{gzw{\isacharunderscore}{\kern0pt}found{\isacharunderscore}{\kern0pt}decA}\ \isafree{mem}\ \isafree{memp}\ \isafree{mpair}\ \isafree{muni}\ \isafree{mpow}\ \isafree{mrep}\ \isafree{msep}\ \isafree{momg}\ \isafree{mch}\ \isafree{gzh}\ \isafree{gzv}}%
}%
\SNIP{Hybrids-Paper-Statements:thm:gzcm-w-rep-0}{%
\isakeywordONE{thm}\isamarkupfalse%
\ gzcm{\isacharunderscore}{\kern0pt}w{\isacharunderscore}{\kern0pt}rep%
\isanewline%
}%
\SNIP{Hybrids-Paper-Statements:thm:gzcm-w-rep-1}{%
\isa{\isaconst{gzw{\isacharunderscore}{\kern0pt}repA}\ \isafree{mem}\ \isafree{memp}\ \isafree{mpair}\ \isafree{muni}\ \isafree{mpow}\ \isafree{mrep}\ \isafree{msep}\ \isafree{momg}\ \isafree{mch}\ \isafree{gzh}\ \isafree{gzv}}%
}%
\SNIP{Hybrids-Paper-Statements:thm:gzcm-w-sep-0}{%
\isakeywordONE{thm}\isamarkupfalse%
\ gzcm{\isacharunderscore}{\kern0pt}w{\isacharunderscore}{\kern0pt}sep%
\isanewline%
}%
\SNIP{Hybrids-Paper-Statements:thm:gzcm-w-sep-1}{%
\isa{\isaconst{gzw{\isacharunderscore}{\kern0pt}sepA}\ \isafree{mem}\ \isafree{memp}\ \isafree{mpair}\ \isafree{muni}\ \isafree{mpow}\ \isafree{mrep}\ \isafree{msep}\ \isafree{momg}\ \isafree{mch}\ \isafree{gzh}\ \isafree{gzv}}%
}%
\SNIP{Hybrids-Paper-Statements:thm:repF-graph-0}{%
\isakeywordONE{thm}\isamarkupfalse%
\ repF{\isacharunderscore}{\kern0pt}graph%
\isanewline%
}%
\SNIP{Hybrids-Paper-Statements:thm:repF-graph-1}{%
\isa{{\isasymlbrakk}\isafree{gzv}\ \isavar{{\isasymrho}}\ \isavar{a}\ {\isacharparenleft}{\kern0pt}\isaconst{VS}\ \isavar{A}{\isacharparenright}{\kern0pt}{\isacharsemicolon}{\kern0pt}\ \isaconst{gzTr}\ \isavar{{\isasymrho}}\ {\isacharparenleft}{\kern0pt}\isaconst{gset{\isacharunderscore}{\kern0pt}ops{\isachardot}{\kern0pt}sBall}\ \isaconst{gzMem}\ \isaconst{gzAll}\ \isavar{a}\ {\isacharparenleft}{\kern0pt}\isactrlbold {\isasymlambda}\isaconst{gzS}\ {\isacharparenleft}{\kern0pt}{\isacharparenleft}{\kern0pt}{\isasymupharpoonleft}\isavar{f}{\isacharparenright}{\kern0pt}\ \isactrlbold {\isasymcdot}\ \isactrlbold v\isactrlsub {\isadigit{0}}{\isacharparenright}{\kern0pt}{\isacharparenright}{\kern0pt}{\isacharparenright}{\kern0pt}{\isasymrbrakk}\ {\isasymLongrightarrow}\ {\isacharparenleft}{\kern0pt}{\isasymlambda}\isabound{x}\ \isabound{z}{\isachardot}{\kern0pt}\ \isabound{z}\ {\isacharequal}{\kern0pt}\ \isaconst{gzRepF}\ \isavar{{\isasymrho}}\ \isavar{A}\ \isavar{f}\ \isabound{x}{\isacharparenright}{\kern0pt}\ {\isacharequal}{\kern0pt}\ \isaconst{gzcmRepG}\ \isavar{{\isasymrho}}\ \isavar{A}\ \isavar{f}}%
}%
\SNIP{Hybrids-Paper-Statements:context:crows-0}{%
\isakeywordONE{context}\isamarkupfalse%
\ crows%
}%
\SNIP{Hybrids-Paper-Statements:thm:crows-accept-0}{%
\isakeywordONE{thm}\isamarkupfalse%
\ crows{\isacharunderscore}{\kern0pt}accept%
\isanewline%
}%
\SNIP{Hybrids-Paper-Statements:thm:crows-accept-1}{%
\isa{\isaconst{prf{\isacharunderscore}{\kern0pt}derives{\isachardot}{\kern0pt}valid}\ \isaconst{crD}\ {\isacharparenleft}{\kern0pt}{\isacharparenleft}{\kern0pt}{\isasymemptyset}{\isacharcomma}{\kern0pt}\ \isavar{c}{\isacharparenright}{\kern0pt}\ {\isacharhash}{\kern0pt}\ \isavar{Q}{\isacharparenright}{\kern0pt}\ {\isasymLongrightarrow}\ {\isasymemptyset}\ {\isasymturnstile}\ \isaconst{iChkD}\ \isaconst{crDt}\ {\isacharparenleft}{\kern0pt}\isactrlbold n{\isasymlbrace}{\isacharparenleft}{\kern0pt}{\isasymemptyset}{\isacharcomma}{\kern0pt}\ \isavar{c}{\isacharparenright}{\kern0pt}\ {\isacharhash}{\kern0pt}\ \isavar{Q}{\isasymrbrace}{\isacharparenright}{\kern0pt}\ {\isacharparenleft}{\kern0pt}\isactrlbold n{\isasymlbrace}\isavar{c}{\isasymrbrace}{\isacharparenright}{\kern0pt}}%
}%
\SNIP{Hybrids-Paper-Statements:context:crows-exact-0}{%
\isakeywordONE{context}\isamarkupfalse%
\ crows{\isacharunderscore}{\kern0pt}exact%
}%
\SNIP{Hybrids-Paper-Statements:thm:cxr-accept-0}{%
\isakeywordONE{thm}\isamarkupfalse%
\ cxr{\isacharunderscore}{\kern0pt}accept%
\isanewline%
}%
\SNIP{Hybrids-Paper-Statements:thm:cxr-accept-1}{%
\isa{{\isasymemptyset}\ {\isasymturnstile}\ \isaconst{iChkD}\ {\isacharparenleft}{\kern0pt}\isaconst{drvChkIdxG}\ \isafree{Rd}{\isacharparenright}{\kern0pt}\ {\isacharparenleft}{\kern0pt}\isactrlbold n\isavar{L}{\isacharparenright}{\kern0pt}\ {\isacharparenleft}{\kern0pt}\isactrlbold n{\isasymlbrace}\isavar{c}{\isasymrbrace}{\isacharparenright}{\kern0pt}\ {\isasymLongrightarrow}\ {\isasymexists}\isabound{P}{\isachardot}{\kern0pt}\ \isavar{L}\ {\isacharequal}{\kern0pt}\ {\isasymlbrace}\isabound{P}{\isasymrbrace}\ {\isasymand}\ \isaconst{prf{\isacharunderscore}{\kern0pt}derives{\isachardot}{\kern0pt}proves}\ {\isacharparenleft}{\kern0pt}\isaconst{cz{\isacharunderscore}{\kern0pt}DR}\ \isafree{Rr}{\isacharparenright}{\kern0pt}\ \isabound{P}\ {\isasymemptyset}\ \isavar{c}\ {\isasymand}\ {\isacharparenleft}{\kern0pt}{\isasymforall}\isabound{{\isasymDelta}}\ \isabound{d}{\isachardot}{\kern0pt}\ \isabound{P}\ {\isasymC}{\isasymlbrakk}\isabound{{\isasymDelta}}\ {\isasymturnstile}\ \isabound{d}{\isasymrbrakk}\ {\isasymlongrightarrow}\ \isafree{Inv}\ \isabound{{\isasymDelta}}\ \isabound{d}{\isacharparenright}{\kern0pt}}%
}%
\SNIP{Hybrids-Paper-Statements:context:fo-struct+2-0}{%
\isakeywordONE{context}\isamarkupfalse%
\ fo{\isacharunderscore}{\kern0pt}struct%
}%
\SNIP{Hybrids-Paper-Statements:thm:cz-SatL-E-0}{%
\isakeywordONE{thm}\isamarkupfalse%
\ cz{\isacharunderscore}{\kern0pt}SatL{\isacharunderscore}{\kern0pt}E%
\isanewline%
}%
\SNIP{Hybrids-Paper-Statements:thm:cz-SatL-E-1}{%
\isa{{\isasymlbrakk}\isavar{{\isasymGamma}}\ {\isasymturnstile}\ \isaconst{cz{\isacharunderscore}{\kern0pt}SatL}\ \isavar{l}\ \isavar{e}{\isacharsemicolon}{\kern0pt}\ \isavar{{\isasymGamma}}\ {\isasymturnstile}\ \isavar{x}\ \isactrlbold N{\isacharsemicolon}{\kern0pt}\ \isavar{{\isasymGamma}}\ {\isasymturnstile}\ \isaconst{rga{\isachardot}{\kern0pt}gapSub}\ {\isacharparenleft}{\kern0pt}\isactrlbold S\ \isavar{x}{\isacharparenright}{\kern0pt}\ {\isacharparenleft}{\kern0pt}\isaconst{rga{\isachardot}{\kern0pt}cmp}\ \isaconst{rga{\isachardot}{\kern0pt}length{\isacharunderscore}{\kern0pt}encIdx}\ \isactrlbold {\isasymcdot}\ \isavar{l}\ \isactrlbold {\isasymcdot}\ \isavar{l}{\isacharparenright}{\kern0pt}\ \isactrlbold {\isacharequal}{\kern0pt}\ \isactrlbold {\isadigit{0}}{\isasymrbrakk}\ {\isasymLongrightarrow}\ \isavar{{\isasymGamma}}\ {\isasymturnstile}\ \isaconst{zsx{\isacharunderscore}{\kern0pt}Sat}\ {\isacharparenleft}{\kern0pt}\isaconst{rga{\isachardot}{\kern0pt}lstIdx}\ \isavar{l}\ \isavar{x}{\isacharparenright}{\kern0pt}\ \isavar{e}}%
}%
\SNIP{Hybrids-Paper-Statements:thm:cz-SatL-len0-0}{%
\isakeywordONE{thm}\isamarkupfalse%
\ cz{\isacharunderscore}{\kern0pt}SatL{\isacharunderscore}{\kern0pt}len{\isadigit{0}}%
\isanewline%
}%
\SNIP{Hybrids-Paper-Statements:thm:cz-SatL-len0-1}{%
\isa{{\isasymlbrakk}\isaconst{wfcW}\ \isafree{W}\ \isavar{{\isasymGamma}}{\isacharsemicolon}{\kern0pt}\ \isaconst{wft}\ \isavar{l}{\isacharsemicolon}{\kern0pt}\ \isavar{{\isasymGamma}}\ {\isasymturnstile}\ \isavar{l}\ \isactrlbold N{\isacharsemicolon}{\kern0pt}\ \isafree{W}\ \isavar{e}{\isacharsemicolon}{\kern0pt}\ \isavar{{\isasymGamma}}\ {\isasymturnstile}\ \isaconst{rga{\isachardot}{\kern0pt}cmp}\ \isaconst{rga{\isachardot}{\kern0pt}length{\isacharunderscore}{\kern0pt}encIdx}\ \isactrlbold {\isasymcdot}\ \isavar{l}\ \isactrlbold {\isasymcdot}\ \isavar{l}\ \isactrlbold {\isacharequal}{\kern0pt}\ \isactrlbold {\isadigit{0}}{\isasymrbrakk}\ {\isasymLongrightarrow}\ \isavar{{\isasymGamma}}\ {\isasymturnstile}\ \isaconst{cz{\isacharunderscore}{\kern0pt}SatL}\ \isavar{l}\ \isavar{e}}%
}%
\SNIP{Hybrids-Paper-Statements:thm:cz-SatL-mem-0}{%
\isakeywordONE{thm}\isamarkupfalse%
\ cz{\isacharunderscore}{\kern0pt}SatL{\isacharunderscore}{\kern0pt}mem%
\isanewline%
}%
\SNIP{Hybrids-Paper-Statements:thm:cz-SatL-mem-1}{%
\isa{{\isasymlbrakk}\isaconst{wfcW}\ \isafree{W}\ \isavar{{\isasymGamma}}{\isacharsemicolon}{\kern0pt}\ \isavar{{\isasymGamma}}\ {\isasymturnstile}\ \isaconst{cz{\isacharunderscore}{\kern0pt}SatL}\ \isavar{H}\ \isavar{e}{\isacharsemicolon}{\kern0pt}\ \isavar{{\isasymGamma}}\ {\isasymturnstile}\ \isavar{H}\ \isactrlbold N{\isacharsemicolon}{\kern0pt}\ \isavar{{\isasymGamma}}\ {\isasymturnstile}\ \isavar{y}\ \isactrlbold N{\isacharsemicolon}{\kern0pt}\ \isaconst{wft}\ \isavar{H}{\isacharsemicolon}{\kern0pt}\ \isaconst{wft}\ \isavar{y}{\isacharsemicolon}{\kern0pt}\ \isafree{W}\ \isavar{e}{\isacharsemicolon}{\kern0pt}\ \isavar{{\isasymGamma}}\ {\isasymturnstile}\ \isaconst{rga{\isachardot}{\kern0pt}cmp}\ \isaconst{rga{\isachardot}{\kern0pt}insetHdIdx}\ \isactrlbold {\isasymcdot}\ \isaconst{rga{\isachardot}{\kern0pt}cpPair}\ {\isacharparenleft}{\kern0pt}\isactrlbold S\ \isavar{y}{\isacharparenright}{\kern0pt}\ \isavar{H}\ \isactrlbold {\isasymcdot}\ {\isacharparenleft}{\kern0pt}\isaconst{rga{\isachardot}{\kern0pt}cmp}\ \isaconst{rga{\isachardot}{\kern0pt}length{\isacharunderscore}{\kern0pt}encIdx}\ \isactrlbold {\isasymcdot}\ \isavar{H}\ \isactrlbold {\isasymcdot}\ \isavar{H}{\isacharparenright}{\kern0pt}\ \isactrlbold {\isasymnoteq}\ \isactrlbold {\isadigit{0}}{\isasymrbrakk}\ {\isasymLongrightarrow}\ \isavar{{\isasymGamma}}\ {\isasymturnstile}\ \isaconst{zsx{\isacharunderscore}{\kern0pt}Sat}\ \isavar{y}\ \isavar{e}}%
}%
\SNIP{Hybrids-Paper-Statements:thm:satx-iffI-0}{%
\isakeywordONE{thm}\isamarkupfalse%
\ satx{\isacharunderscore}{\kern0pt}iffI%
\isanewline%
}%
\SNIP{Hybrids-Paper-Statements:thm:satx-iffI-1}{%
\isa{{\isasymlbrakk}\isavar{{\isasymGamma}}\ {\isasymturnstile}\ \isavar{a}\ \isactrlbold B{\isacharsemicolon}{\kern0pt}\ \isavar{{\isasymGamma}}\ {\isasymturnstile}\ \isavar{b}\ \isactrlbold B{\isacharsemicolon}{\kern0pt}\ \isavar{a}\ {\isasymtriangleright}\ \isavar{{\isasymGamma}}\ {\isasymturnstile}\ \isavar{b}{\isacharsemicolon}{\kern0pt}\ \isavar{b}\ {\isasymtriangleright}\ \isavar{{\isasymGamma}}\ {\isasymturnstile}\ \isavar{a}{\isasymrbrakk}\ {\isasymLongrightarrow}\ \isavar{{\isasymGamma}}\ {\isasymturnstile}\ \isaconst{satx{\isacharunderscore}{\kern0pt}iff}\ \isavar{a}\ \isavar{b}}%
}%
\SNIP{Hybrids-Paper-Statements:thm:zsx-Sat-cong-0}{%
\isakeywordONE{thm}\isamarkupfalse%
\ zsx{\isacharunderscore}{\kern0pt}Sat{\isacharunderscore}{\kern0pt}cong%
\isanewline%
}%
\SNIP{Hybrids-Paper-Statements:thm:zsx-Sat-cong-1}{%
\isa{{\isasymlbrakk}\isavar{{\isasymGamma}}\ {\isasymturnstile}\ \isavar{a}\ \isactrlbold {\isacharequal}{\kern0pt}\ \isavar{b}{\isacharsemicolon}{\kern0pt}\ \isafree{W}\ \isavar{e}{\isacharsemicolon}{\kern0pt}\ \isavar{{\isasymGamma}}\ {\isasymturnstile}\ \isaconst{zsx{\isacharunderscore}{\kern0pt}Sat}\ \isavar{a}\ \isavar{e}{\isasymrbrakk}\ {\isasymLongrightarrow}\ \isavar{{\isasymGamma}}\ {\isasymturnstile}\ \isaconst{zsx{\isacharunderscore}{\kern0pt}Sat}\ \isavar{b}\ \isavar{e}\isasep\isanewline%
}%
\SNIP{Hybrids-Paper-Statements:thm:zsx-Sat-cong-2}{%
{\isasymlbrakk}\isavar{{\isasymGamma}}\ {\isasymturnstile}\ \isavar{a}\ \isactrlbold {\isacharequal}{\kern0pt}\ \isavar{b}{\isacharsemicolon}{\kern0pt}\ \isafree{W}\ \isavar{e}{\isacharsemicolon}{\kern0pt}\ \isavar{{\isasymGamma}}\ {\isasymturnstile}\ \isactrlbold {\isasymnot}\isaconst{zsx{\isacharunderscore}{\kern0pt}Sat}\ \isavar{a}\ \isavar{e}{\isasymrbrakk}\ {\isasymLongrightarrow}\ \isavar{{\isasymGamma}}\ {\isasymturnstile}\ \isactrlbold {\isasymnot}\isaconst{zsx{\isacharunderscore}{\kern0pt}Sat}\ \isavar{b}\ \isavar{e}}%
}%
\SNIP{Hybrids-Paper-Statements:thm:zsx-inv-All-0}{%
\isakeywordONE{thm}\isamarkupfalse%
\ zsx{\isacharunderscore}{\kern0pt}inv{\isacharunderscore}{\kern0pt}All%
\isanewline%
}%
\SNIP{Hybrids-Paper-Statements:thm:zsx-inv-All-1}{%
\isa{{\isasymlbrakk}\isavar{{\isasymGamma}}\ {\isasymturnstile}\ \isavar{d}\ \isactrlbold N{\isacharsemicolon}{\kern0pt}\ \isaconst{wft}\ \isavar{d}{\isacharsemicolon}{\kern0pt}\ \isafree{W}\ \isavar{e}{\isacharsemicolon}{\kern0pt}\ \isavar{{\isasymGamma}}\ {\isasymturnstile}\ \isaconst{zsx{\isacharunderscore}{\kern0pt}Sat}\ {\isacharparenleft}{\kern0pt}\isaconst{rga{\isachardot}{\kern0pt}zsx{\isacharunderscore}{\kern0pt}mkAll}\ \isavar{d}{\isacharparenright}{\kern0pt}\ \isavar{e}{\isacharsemicolon}{\kern0pt}\ \isavar{{\isasymGamma}}\ {\isasymturnstile}\ \isafree{Dm}\ \isavar{x}{\isasymrbrakk}\ {\isasymLongrightarrow}\ \isavar{{\isasymGamma}}\ {\isasymturnstile}\ \isaconst{zsx{\isacharunderscore}{\kern0pt}Sat}\ \isavar{d}\ {\isacharparenleft}{\kern0pt}\isafree{Ep}\ \isavar{x}\ \isavar{e}{\isacharparenright}{\kern0pt}\isasep\isanewline%
}%
\SNIP{Hybrids-Paper-Statements:thm:zsx-inv-All-2}{%
{\isasymlbrakk}\isavar{{\isasymGamma}}\ {\isasymturnstile}\ \isavar{d}\ \isactrlbold N{\isacharsemicolon}{\kern0pt}\ \isaconst{wft}\ \isavar{d}{\isacharsemicolon}{\kern0pt}\ \isafree{W}\ \isavar{e}{\isacharsemicolon}{\kern0pt}\ \isaconst{wfcW}\ \isafree{W}\ \isavar{{\isasymGamma}}{\isacharsemicolon}{\kern0pt}\ {\isasymAnd}\isabound{{\isasymDelta}}\ \isabound{x}{\isachardot}{\kern0pt}\ {\isasymlbrakk}\isaconst{wfcW}\ \isafree{W}\ \isabound{{\isasymDelta}}{\isacharsemicolon}{\kern0pt}\ {\isasymAnd}\isabound{{\isasymphi}}{\isachardot}{\kern0pt}\ \isavar{{\isasymGamma}}\ {\isasymturnstile}\ \isabound{{\isasymphi}}\ {\isasymLongrightarrow}\ \isabound{{\isasymDelta}}\ {\isasymturnstile}\ \isabound{{\isasymphi}}{\isacharsemicolon}{\kern0pt}\ \isabound{{\isasymDelta}}\ {\isasymturnstile}\ \isafree{Dm}\ \isabound{x}{\isasymrbrakk}\ {\isasymLongrightarrow}\ \isabound{{\isasymDelta}}\ {\isasymturnstile}\ \isaconst{zsx{\isacharunderscore}{\kern0pt}Sat}\ \isavar{d}\ {\isacharparenleft}{\kern0pt}\isafree{Ep}\ \isabound{x}\ \isavar{e}{\isacharparenright}{\kern0pt}{\isasymrbrakk}\ {\isasymLongrightarrow}\ \isavar{{\isasymGamma}}\ {\isasymturnstile}\ \isaconst{zsx{\isacharunderscore}{\kern0pt}Sat}\ {\isacharparenleft}{\kern0pt}\isaconst{rga{\isachardot}{\kern0pt}zsx{\isacharunderscore}{\kern0pt}mkAll}\ \isavar{d}{\isacharparenright}{\kern0pt}\ \isavar{e}\isasep\isanewline%
}%
\SNIP{Hybrids-Paper-Statements:thm:zsx-inv-All-3}{%
{\isasymlbrakk}\isavar{{\isasymGamma}}\ {\isasymturnstile}\ \isavar{d}\ \isactrlbold N{\isacharsemicolon}{\kern0pt}\ \isaconst{wft}\ \isavar{d}{\isacharsemicolon}{\kern0pt}\ \isafree{W}\ \isavar{e}{\isacharsemicolon}{\kern0pt}\ \isavar{{\isasymGamma}}\ {\isasymturnstile}\ \isactrlbold {\isasymnot}\isaconst{zsx{\isacharunderscore}{\kern0pt}Sat}\ {\isacharparenleft}{\kern0pt}\isaconst{rga{\isachardot}{\kern0pt}zsx{\isacharunderscore}{\kern0pt}mkAll}\ \isavar{d}{\isacharparenright}{\kern0pt}\ \isavar{e}{\isacharsemicolon}{\kern0pt}\ \isaconst{wfcW}\ \isafree{W}\ \isavar{{\isasymGamma}}{\isacharsemicolon}{\kern0pt}\ {\isasymAnd}\isabound{{\isasymDelta}}\ \isabound{x}{\isachardot}{\kern0pt}\ {\isasymlbrakk}\isaconst{wfcW}\ \isafree{W}\ \isabound{{\isasymDelta}}{\isacharsemicolon}{\kern0pt}\ {\isasymAnd}\isabound{{\isasymphi}}{\isachardot}{\kern0pt}\ \isavar{{\isasymGamma}}\ {\isasymturnstile}\ \isabound{{\isasymphi}}\ {\isasymLongrightarrow}\ \isabound{{\isasymDelta}}\ {\isasymturnstile}\ \isabound{{\isasymphi}}{\isacharsemicolon}{\kern0pt}\ \isabound{{\isasymDelta}}\ {\isasymturnstile}\ \isafree{Dm}\ \isabound{x}{\isacharsemicolon}{\kern0pt}\ \isabound{{\isasymDelta}}\ {\isasymturnstile}\ \isactrlbold {\isasymnot}\isaconst{zsx{\isacharunderscore}{\kern0pt}Sat}\ \isavar{d}\ {\isacharparenleft}{\kern0pt}\isafree{Ep}\ \isabound{x}\ \isavar{e}{\isacharparenright}{\kern0pt}{\isasymrbrakk}\ {\isasymLongrightarrow}\ \isabound{{\isasymDelta}}\ {\isasymturnstile}\ \isavar{q}{\isasymrbrakk}\ {\isasymLongrightarrow}\ \isavar{{\isasymGamma}}\ {\isasymturnstile}\ \isavar{q}\isasep\isanewline%
}%
\SNIP{Hybrids-Paper-Statements:thm:zsx-inv-All-4}{%
{\isasymlbrakk}\isavar{{\isasymGamma}}\ {\isasymturnstile}\ \isavar{d}\ \isactrlbold N{\isacharsemicolon}{\kern0pt}\ \isaconst{wft}\ \isavar{d}{\isacharsemicolon}{\kern0pt}\ \isafree{W}\ \isavar{e}{\isacharsemicolon}{\kern0pt}\ \isavar{{\isasymGamma}}\ {\isasymturnstile}\ \isactrlbold {\isasymnot}\isaconst{zsx{\isacharunderscore}{\kern0pt}Sat}\ \isavar{d}\ {\isacharparenleft}{\kern0pt}\isafree{Ep}\ \isavar{x}\ \isavar{e}{\isacharparenright}{\kern0pt}{\isacharsemicolon}{\kern0pt}\ \isavar{{\isasymGamma}}\ {\isasymturnstile}\ \isafree{Dm}\ \isavar{x}{\isasymrbrakk}\ {\isasymLongrightarrow}\ \isavar{{\isasymGamma}}\ {\isasymturnstile}\ \isactrlbold {\isasymnot}\isaconst{zsx{\isacharunderscore}{\kern0pt}Sat}\ {\isacharparenleft}{\kern0pt}\isaconst{rga{\isachardot}{\kern0pt}zsx{\isacharunderscore}{\kern0pt}mkAll}\ \isavar{d}{\isacharparenright}{\kern0pt}\ \isavar{e}}%
}%
\SNIP{Hybrids-Paper-Statements:thm:zsx-inv-Eq-0}{%
\isakeywordONE{thm}\isamarkupfalse%
\ zsx{\isacharunderscore}{\kern0pt}inv{\isacharunderscore}{\kern0pt}Eq%
\isanewline%
}%
\SNIP{Hybrids-Paper-Statements:thm:zsx-inv-Eq-1}{%
\isa{{\isasymlbrakk}\isavar{{\isasymGamma}}\ {\isasymturnstile}\ \isavar{i}\ \isactrlbold N{\isacharsemicolon}{\kern0pt}\ \isavar{{\isasymGamma}}\ {\isasymturnstile}\ \isavar{j}\ \isactrlbold N{\isacharsemicolon}{\kern0pt}\ \isaconst{wft}\ \isavar{i}{\isacharsemicolon}{\kern0pt}\ \isaconst{wft}\ \isavar{j}{\isacharsemicolon}{\kern0pt}\ \isafree{W}\ \isavar{e}{\isacharsemicolon}{\kern0pt}\ \isavar{{\isasymGamma}}\ {\isasymturnstile}\ \isaconst{zsx{\isacharunderscore}{\kern0pt}Sat}\ {\isacharparenleft}{\kern0pt}\isaconst{rga{\isachardot}{\kern0pt}mkEqS}\ {\isacharparenleft}{\kern0pt}\isaconst{rga{\isachardot}{\kern0pt}zsx{\isacharunderscore}{\kern0pt}vc}\ \isavar{i}{\isacharparenright}{\kern0pt}\ {\isacharparenleft}{\kern0pt}\isaconst{rga{\isachardot}{\kern0pt}zsx{\isacharunderscore}{\kern0pt}vc}\ \isavar{j}{\isacharparenright}{\kern0pt}{\isacharparenright}{\kern0pt}\ \isavar{e}{\isasymrbrakk}\ {\isasymLongrightarrow}\ \isavar{{\isasymGamma}}\ {\isasymturnstile}\ \isafree{At}\ {\isacharparenleft}{\kern0pt}\isaconst{rga{\isachardot}{\kern0pt}mkEqS}\ {\isacharparenleft}{\kern0pt}\isaconst{rga{\isachardot}{\kern0pt}zsx{\isacharunderscore}{\kern0pt}vc}\ \isavar{i}{\isacharparenright}{\kern0pt}\ {\isacharparenleft}{\kern0pt}\isaconst{rga{\isachardot}{\kern0pt}zsx{\isacharunderscore}{\kern0pt}vc}\ \isavar{j}{\isacharparenright}{\kern0pt}{\isacharparenright}{\kern0pt}\ \isavar{e}\isasep\isanewline%
}%
\SNIP{Hybrids-Paper-Statements:thm:zsx-inv-Eq-2}{%
{\isasymlbrakk}\isavar{{\isasymGamma}}\ {\isasymturnstile}\ \isavar{i}\ \isactrlbold N{\isacharsemicolon}{\kern0pt}\ \isavar{{\isasymGamma}}\ {\isasymturnstile}\ \isavar{j}\ \isactrlbold N{\isacharsemicolon}{\kern0pt}\ \isaconst{wft}\ \isavar{i}{\isacharsemicolon}{\kern0pt}\ \isaconst{wft}\ \isavar{j}{\isacharsemicolon}{\kern0pt}\ \isafree{W}\ \isavar{e}{\isacharsemicolon}{\kern0pt}\ \isavar{{\isasymGamma}}\ {\isasymturnstile}\ \isafree{At}\ {\isacharparenleft}{\kern0pt}\isaconst{rga{\isachardot}{\kern0pt}mkEqS}\ {\isacharparenleft}{\kern0pt}\isaconst{rga{\isachardot}{\kern0pt}zsx{\isacharunderscore}{\kern0pt}vc}\ \isavar{i}{\isacharparenright}{\kern0pt}\ {\isacharparenleft}{\kern0pt}\isaconst{rga{\isachardot}{\kern0pt}zsx{\isacharunderscore}{\kern0pt}vc}\ \isavar{j}{\isacharparenright}{\kern0pt}{\isacharparenright}{\kern0pt}\ \isavar{e}{\isasymrbrakk}\ {\isasymLongrightarrow}\ \isavar{{\isasymGamma}}\ {\isasymturnstile}\ \isaconst{zsx{\isacharunderscore}{\kern0pt}Sat}\ {\isacharparenleft}{\kern0pt}\isaconst{rga{\isachardot}{\kern0pt}mkEqS}\ {\isacharparenleft}{\kern0pt}\isaconst{rga{\isachardot}{\kern0pt}zsx{\isacharunderscore}{\kern0pt}vc}\ \isavar{i}{\isacharparenright}{\kern0pt}\ {\isacharparenleft}{\kern0pt}\isaconst{rga{\isachardot}{\kern0pt}zsx{\isacharunderscore}{\kern0pt}vc}\ \isavar{j}{\isacharparenright}{\kern0pt}{\isacharparenright}{\kern0pt}\ \isavar{e}\isasep\isanewline%
}%
\SNIP{Hybrids-Paper-Statements:thm:zsx-inv-Eq-3}{%
{\isasymlbrakk}\isavar{{\isasymGamma}}\ {\isasymturnstile}\ \isavar{i}\ \isactrlbold N{\isacharsemicolon}{\kern0pt}\ \isavar{{\isasymGamma}}\ {\isasymturnstile}\ \isavar{j}\ \isactrlbold N{\isacharsemicolon}{\kern0pt}\ \isaconst{wft}\ \isavar{i}{\isacharsemicolon}{\kern0pt}\ \isaconst{wft}\ \isavar{j}{\isacharsemicolon}{\kern0pt}\ \isafree{W}\ \isavar{e}{\isacharsemicolon}{\kern0pt}\ \isavar{{\isasymGamma}}\ {\isasymturnstile}\ \isactrlbold {\isasymnot}\isaconst{zsx{\isacharunderscore}{\kern0pt}Sat}\ {\isacharparenleft}{\kern0pt}\isaconst{rga{\isachardot}{\kern0pt}mkEqS}\ {\isacharparenleft}{\kern0pt}\isaconst{rga{\isachardot}{\kern0pt}zsx{\isacharunderscore}{\kern0pt}vc}\ \isavar{i}{\isacharparenright}{\kern0pt}\ {\isacharparenleft}{\kern0pt}\isaconst{rga{\isachardot}{\kern0pt}zsx{\isacharunderscore}{\kern0pt}vc}\ \isavar{j}{\isacharparenright}{\kern0pt}{\isacharparenright}{\kern0pt}\ \isavar{e}{\isasymrbrakk}\ {\isasymLongrightarrow}\ \isavar{{\isasymGamma}}\ {\isasymturnstile}\ \isactrlbold {\isasymnot}\isafree{At}\ {\isacharparenleft}{\kern0pt}\isaconst{rga{\isachardot}{\kern0pt}mkEqS}\ {\isacharparenleft}{\kern0pt}\isaconst{rga{\isachardot}{\kern0pt}zsx{\isacharunderscore}{\kern0pt}vc}\ \isavar{i}{\isacharparenright}{\kern0pt}\ {\isacharparenleft}{\kern0pt}\isaconst{rga{\isachardot}{\kern0pt}zsx{\isacharunderscore}{\kern0pt}vc}\ \isavar{j}{\isacharparenright}{\kern0pt}{\isacharparenright}{\kern0pt}\ \isavar{e}\isasep\isanewline%
}%
\SNIP{Hybrids-Paper-Statements:thm:zsx-inv-Eq-4}{%
{\isasymlbrakk}\isavar{{\isasymGamma}}\ {\isasymturnstile}\ \isavar{i}\ \isactrlbold N{\isacharsemicolon}{\kern0pt}\ \isavar{{\isasymGamma}}\ {\isasymturnstile}\ \isavar{j}\ \isactrlbold N{\isacharsemicolon}{\kern0pt}\ \isaconst{wft}\ \isavar{i}{\isacharsemicolon}{\kern0pt}\ \isaconst{wft}\ \isavar{j}{\isacharsemicolon}{\kern0pt}\ \isafree{W}\ \isavar{e}{\isacharsemicolon}{\kern0pt}\ \isavar{{\isasymGamma}}\ {\isasymturnstile}\ \isactrlbold {\isasymnot}\isafree{At}\ {\isacharparenleft}{\kern0pt}\isaconst{rga{\isachardot}{\kern0pt}mkEqS}\ {\isacharparenleft}{\kern0pt}\isaconst{rga{\isachardot}{\kern0pt}zsx{\isacharunderscore}{\kern0pt}vc}\ \isavar{i}{\isacharparenright}{\kern0pt}\ {\isacharparenleft}{\kern0pt}\isaconst{rga{\isachardot}{\kern0pt}zsx{\isacharunderscore}{\kern0pt}vc}\ \isavar{j}{\isacharparenright}{\kern0pt}{\isacharparenright}{\kern0pt}\ \isavar{e}{\isasymrbrakk}\ {\isasymLongrightarrow}\ \isavar{{\isasymGamma}}\ {\isasymturnstile}\ \isactrlbold {\isasymnot}\isaconst{zsx{\isacharunderscore}{\kern0pt}Sat}\ {\isacharparenleft}{\kern0pt}\isaconst{rga{\isachardot}{\kern0pt}mkEqS}\ {\isacharparenleft}{\kern0pt}\isaconst{rga{\isachardot}{\kern0pt}zsx{\isacharunderscore}{\kern0pt}vc}\ \isavar{i}{\isacharparenright}{\kern0pt}\ {\isacharparenleft}{\kern0pt}\isaconst{rga{\isachardot}{\kern0pt}zsx{\isacharunderscore}{\kern0pt}vc}\ \isavar{j}{\isacharparenright}{\kern0pt}{\isacharparenright}{\kern0pt}\ \isavar{e}}%
}%
\SNIP{Hybrids-Paper-Statements:thm:zsx-inv-In-0}{%
\isakeywordONE{thm}\isamarkupfalse%
\ zsx{\isacharunderscore}{\kern0pt}inv{\isacharunderscore}{\kern0pt}In%
\isanewline%
}%
\SNIP{Hybrids-Paper-Statements:thm:zsx-inv-In-1}{%
\isa{{\isasymlbrakk}\isavar{{\isasymGamma}}\ {\isasymturnstile}\ \isavar{i}\ \isactrlbold N{\isacharsemicolon}{\kern0pt}\ \isavar{{\isasymGamma}}\ {\isasymturnstile}\ \isavar{j}\ \isactrlbold N{\isacharsemicolon}{\kern0pt}\ \isaconst{wft}\ \isavar{i}{\isacharsemicolon}{\kern0pt}\ \isaconst{wft}\ \isavar{j}{\isacharsemicolon}{\kern0pt}\ \isafree{W}\ \isavar{e}{\isacharsemicolon}{\kern0pt}\ \isavar{{\isasymGamma}}\ {\isasymturnstile}\ \isaconst{zsx{\isacharunderscore}{\kern0pt}Sat}\ {\isacharparenleft}{\kern0pt}\isaconst{rga{\isachardot}{\kern0pt}zsx{\isacharunderscore}{\kern0pt}mkIn}\ {\isacharparenleft}{\kern0pt}\isaconst{rga{\isachardot}{\kern0pt}zsx{\isacharunderscore}{\kern0pt}vc}\ \isavar{i}{\isacharparenright}{\kern0pt}\ {\isacharparenleft}{\kern0pt}\isaconst{rga{\isachardot}{\kern0pt}zsx{\isacharunderscore}{\kern0pt}vc}\ \isavar{j}{\isacharparenright}{\kern0pt}{\isacharparenright}{\kern0pt}\ \isavar{e}{\isasymrbrakk}\ {\isasymLongrightarrow}\ \isavar{{\isasymGamma}}\ {\isasymturnstile}\ \isafree{At}\ {\isacharparenleft}{\kern0pt}\isaconst{rga{\isachardot}{\kern0pt}zsx{\isacharunderscore}{\kern0pt}mkIn}\ {\isacharparenleft}{\kern0pt}\isaconst{rga{\isachardot}{\kern0pt}zsx{\isacharunderscore}{\kern0pt}vc}\ \isavar{i}{\isacharparenright}{\kern0pt}\ {\isacharparenleft}{\kern0pt}\isaconst{rga{\isachardot}{\kern0pt}zsx{\isacharunderscore}{\kern0pt}vc}\ \isavar{j}{\isacharparenright}{\kern0pt}{\isacharparenright}{\kern0pt}\ \isavar{e}\isasep\isanewline%
}%
\SNIP{Hybrids-Paper-Statements:thm:zsx-inv-In-2}{%
{\isasymlbrakk}\isavar{{\isasymGamma}}\ {\isasymturnstile}\ \isavar{i}\ \isactrlbold N{\isacharsemicolon}{\kern0pt}\ \isavar{{\isasymGamma}}\ {\isasymturnstile}\ \isavar{j}\ \isactrlbold N{\isacharsemicolon}{\kern0pt}\ \isaconst{wft}\ \isavar{i}{\isacharsemicolon}{\kern0pt}\ \isaconst{wft}\ \isavar{j}{\isacharsemicolon}{\kern0pt}\ \isafree{W}\ \isavar{e}{\isacharsemicolon}{\kern0pt}\ \isavar{{\isasymGamma}}\ {\isasymturnstile}\ \isafree{At}\ {\isacharparenleft}{\kern0pt}\isaconst{rga{\isachardot}{\kern0pt}zsx{\isacharunderscore}{\kern0pt}mkIn}\ {\isacharparenleft}{\kern0pt}\isaconst{rga{\isachardot}{\kern0pt}zsx{\isacharunderscore}{\kern0pt}vc}\ \isavar{i}{\isacharparenright}{\kern0pt}\ {\isacharparenleft}{\kern0pt}\isaconst{rga{\isachardot}{\kern0pt}zsx{\isacharunderscore}{\kern0pt}vc}\ \isavar{j}{\isacharparenright}{\kern0pt}{\isacharparenright}{\kern0pt}\ \isavar{e}{\isasymrbrakk}\ {\isasymLongrightarrow}\ \isavar{{\isasymGamma}}\ {\isasymturnstile}\ \isaconst{zsx{\isacharunderscore}{\kern0pt}Sat}\ {\isacharparenleft}{\kern0pt}\isaconst{rga{\isachardot}{\kern0pt}zsx{\isacharunderscore}{\kern0pt}mkIn}\ {\isacharparenleft}{\kern0pt}\isaconst{rga{\isachardot}{\kern0pt}zsx{\isacharunderscore}{\kern0pt}vc}\ \isavar{i}{\isacharparenright}{\kern0pt}\ {\isacharparenleft}{\kern0pt}\isaconst{rga{\isachardot}{\kern0pt}zsx{\isacharunderscore}{\kern0pt}vc}\ \isavar{j}{\isacharparenright}{\kern0pt}{\isacharparenright}{\kern0pt}\ \isavar{e}\isasep\isanewline%
}%
\SNIP{Hybrids-Paper-Statements:thm:zsx-inv-In-3}{%
{\isasymlbrakk}\isavar{{\isasymGamma}}\ {\isasymturnstile}\ \isavar{i}\ \isactrlbold N{\isacharsemicolon}{\kern0pt}\ \isavar{{\isasymGamma}}\ {\isasymturnstile}\ \isavar{j}\ \isactrlbold N{\isacharsemicolon}{\kern0pt}\ \isaconst{wft}\ \isavar{i}{\isacharsemicolon}{\kern0pt}\ \isaconst{wft}\ \isavar{j}{\isacharsemicolon}{\kern0pt}\ \isafree{W}\ \isavar{e}{\isacharsemicolon}{\kern0pt}\ \isavar{{\isasymGamma}}\ {\isasymturnstile}\ \isactrlbold {\isasymnot}\isaconst{zsx{\isacharunderscore}{\kern0pt}Sat}\ {\isacharparenleft}{\kern0pt}\isaconst{rga{\isachardot}{\kern0pt}zsx{\isacharunderscore}{\kern0pt}mkIn}\ {\isacharparenleft}{\kern0pt}\isaconst{rga{\isachardot}{\kern0pt}zsx{\isacharunderscore}{\kern0pt}vc}\ \isavar{i}{\isacharparenright}{\kern0pt}\ {\isacharparenleft}{\kern0pt}\isaconst{rga{\isachardot}{\kern0pt}zsx{\isacharunderscore}{\kern0pt}vc}\ \isavar{j}{\isacharparenright}{\kern0pt}{\isacharparenright}{\kern0pt}\ \isavar{e}{\isasymrbrakk}\ {\isasymLongrightarrow}\ \isavar{{\isasymGamma}}\ {\isasymturnstile}\ \isactrlbold {\isasymnot}\isafree{At}\ {\isacharparenleft}{\kern0pt}\isaconst{rga{\isachardot}{\kern0pt}zsx{\isacharunderscore}{\kern0pt}mkIn}\ {\isacharparenleft}{\kern0pt}\isaconst{rga{\isachardot}{\kern0pt}zsx{\isacharunderscore}{\kern0pt}vc}\ \isavar{i}{\isacharparenright}{\kern0pt}\ {\isacharparenleft}{\kern0pt}\isaconst{rga{\isachardot}{\kern0pt}zsx{\isacharunderscore}{\kern0pt}vc}\ \isavar{j}{\isacharparenright}{\kern0pt}{\isacharparenright}{\kern0pt}\ \isavar{e}\isasep\isanewline%
}%
\SNIP{Hybrids-Paper-Statements:thm:zsx-inv-In-4}{%
{\isasymlbrakk}\isavar{{\isasymGamma}}\ {\isasymturnstile}\ \isavar{i}\ \isactrlbold N{\isacharsemicolon}{\kern0pt}\ \isavar{{\isasymGamma}}\ {\isasymturnstile}\ \isavar{j}\ \isactrlbold N{\isacharsemicolon}{\kern0pt}\ \isaconst{wft}\ \isavar{i}{\isacharsemicolon}{\kern0pt}\ \isaconst{wft}\ \isavar{j}{\isacharsemicolon}{\kern0pt}\ \isafree{W}\ \isavar{e}{\isacharsemicolon}{\kern0pt}\ \isavar{{\isasymGamma}}\ {\isasymturnstile}\ \isactrlbold {\isasymnot}\isafree{At}\ {\isacharparenleft}{\kern0pt}\isaconst{rga{\isachardot}{\kern0pt}zsx{\isacharunderscore}{\kern0pt}mkIn}\ {\isacharparenleft}{\kern0pt}\isaconst{rga{\isachardot}{\kern0pt}zsx{\isacharunderscore}{\kern0pt}vc}\ \isavar{i}{\isacharparenright}{\kern0pt}\ {\isacharparenleft}{\kern0pt}\isaconst{rga{\isachardot}{\kern0pt}zsx{\isacharunderscore}{\kern0pt}vc}\ \isavar{j}{\isacharparenright}{\kern0pt}{\isacharparenright}{\kern0pt}\ \isavar{e}{\isasymrbrakk}\ {\isasymLongrightarrow}\ \isavar{{\isasymGamma}}\ {\isasymturnstile}\ \isactrlbold {\isasymnot}\isaconst{zsx{\isacharunderscore}{\kern0pt}Sat}\ {\isacharparenleft}{\kern0pt}\isaconst{rga{\isachardot}{\kern0pt}zsx{\isacharunderscore}{\kern0pt}mkIn}\ {\isacharparenleft}{\kern0pt}\isaconst{rga{\isachardot}{\kern0pt}zsx{\isacharunderscore}{\kern0pt}vc}\ \isavar{i}{\isacharparenright}{\kern0pt}\ {\isacharparenleft}{\kern0pt}\isaconst{rga{\isachardot}{\kern0pt}zsx{\isacharunderscore}{\kern0pt}vc}\ \isavar{j}{\isacharparenright}{\kern0pt}{\isacharparenright}{\kern0pt}\ \isavar{e}}%
}%
\SNIP{Hybrids-Paper-Statements:thm:zsx-inv-Neg-0}{%
\isakeywordONE{thm}\isamarkupfalse%
\ zsx{\isacharunderscore}{\kern0pt}inv{\isacharunderscore}{\kern0pt}Neg%
\isanewline%
}%
\SNIP{Hybrids-Paper-Statements:thm:zsx-inv-Neg-1}{%
\isa{{\isasymlbrakk}\isavar{{\isasymGamma}}\ {\isasymturnstile}\ \isavar{d}\ \isactrlbold N{\isacharsemicolon}{\kern0pt}\ \isaconst{wft}\ \isavar{d}{\isacharsemicolon}{\kern0pt}\ \isafree{W}\ \isavar{e}{\isacharsemicolon}{\kern0pt}\ \isavar{{\isasymGamma}}\ {\isasymturnstile}\ \isaconst{zsx{\isacharunderscore}{\kern0pt}Sat}\ {\isacharparenleft}{\kern0pt}\isaconst{rga{\isachardot}{\kern0pt}mkNegS}\ \isavar{d}{\isacharparenright}{\kern0pt}\ \isavar{e}{\isasymrbrakk}\ {\isasymLongrightarrow}\ \isavar{{\isasymGamma}}\ {\isasymturnstile}\ \isactrlbold {\isasymnot}\isaconst{zsx{\isacharunderscore}{\kern0pt}Sat}\ \isavar{d}\ \isavar{e}\isasep\isanewline%
}%
\SNIP{Hybrids-Paper-Statements:thm:zsx-inv-Neg-2}{%
{\isasymlbrakk}\isavar{{\isasymGamma}}\ {\isasymturnstile}\ \isavar{d}\ \isactrlbold N{\isacharsemicolon}{\kern0pt}\ \isaconst{wft}\ \isavar{d}{\isacharsemicolon}{\kern0pt}\ \isafree{W}\ \isavar{e}{\isacharsemicolon}{\kern0pt}\ \isavar{{\isasymGamma}}\ {\isasymturnstile}\ \isactrlbold {\isasymnot}\isaconst{zsx{\isacharunderscore}{\kern0pt}Sat}\ \isavar{d}\ \isavar{e}{\isasymrbrakk}\ {\isasymLongrightarrow}\ \isavar{{\isasymGamma}}\ {\isasymturnstile}\ \isaconst{zsx{\isacharunderscore}{\kern0pt}Sat}\ {\isacharparenleft}{\kern0pt}\isaconst{rga{\isachardot}{\kern0pt}mkNegS}\ \isavar{d}{\isacharparenright}{\kern0pt}\ \isavar{e}\isasep\isanewline%
}%
\SNIP{Hybrids-Paper-Statements:thm:zsx-inv-Neg-3}{%
{\isasymlbrakk}\isavar{{\isasymGamma}}\ {\isasymturnstile}\ \isavar{d}\ \isactrlbold N{\isacharsemicolon}{\kern0pt}\ \isaconst{wft}\ \isavar{d}{\isacharsemicolon}{\kern0pt}\ \isafree{W}\ \isavar{e}{\isacharsemicolon}{\kern0pt}\ \isavar{{\isasymGamma}}\ {\isasymturnstile}\ \isactrlbold {\isasymnot}\isaconst{zsx{\isacharunderscore}{\kern0pt}Sat}\ {\isacharparenleft}{\kern0pt}\isaconst{rga{\isachardot}{\kern0pt}mkNegS}\ \isavar{d}{\isacharparenright}{\kern0pt}\ \isavar{e}{\isasymrbrakk}\ {\isasymLongrightarrow}\ \isavar{{\isasymGamma}}\ {\isasymturnstile}\ \isaconst{zsx{\isacharunderscore}{\kern0pt}Sat}\ \isavar{d}\ \isavar{e}\isasep\isanewline%
}%
\SNIP{Hybrids-Paper-Statements:thm:zsx-inv-Neg-4}{%
{\isasymlbrakk}\isavar{{\isasymGamma}}\ {\isasymturnstile}\ \isavar{d}\ \isactrlbold N{\isacharsemicolon}{\kern0pt}\ \isaconst{wft}\ \isavar{d}{\isacharsemicolon}{\kern0pt}\ \isafree{W}\ \isavar{e}{\isacharsemicolon}{\kern0pt}\ \isavar{{\isasymGamma}}\ {\isasymturnstile}\ \isaconst{zsx{\isacharunderscore}{\kern0pt}Sat}\ \isavar{d}\ \isavar{e}{\isasymrbrakk}\ {\isasymLongrightarrow}\ \isavar{{\isasymGamma}}\ {\isasymturnstile}\ \isactrlbold {\isasymnot}\isaconst{zsx{\isacharunderscore}{\kern0pt}Sat}\ {\isacharparenleft}{\kern0pt}\isaconst{rga{\isachardot}{\kern0pt}mkNegS}\ \isavar{d}{\isacharparenright}{\kern0pt}\ \isavar{e}}%
}%
\SNIP{Hybrids-Paper-Statements:thm:zsx-inv-Or-0}{%
\isakeywordONE{thm}\isamarkupfalse%
\ zsx{\isacharunderscore}{\kern0pt}inv{\isacharunderscore}{\kern0pt}Or%
\isanewline%
}%
\SNIP{Hybrids-Paper-Statements:thm:zsx-inv-Or-1}{%
\isa{{\isasymlbrakk}\isavar{{\isasymGamma}}\ {\isasymturnstile}\ \isavar{a}\ \isactrlbold N{\isacharsemicolon}{\kern0pt}\ \isavar{{\isasymGamma}}\ {\isasymturnstile}\ \isavar{b}\ \isactrlbold N{\isacharsemicolon}{\kern0pt}\ \isaconst{wft}\ \isavar{a}{\isacharsemicolon}{\kern0pt}\ \isaconst{wft}\ \isavar{b}{\isacharsemicolon}{\kern0pt}\ \isafree{W}\ \isavar{e}{\isacharsemicolon}{\kern0pt}\ \isavar{{\isasymGamma}}\ {\isasymturnstile}\ \isaconst{zsx{\isacharunderscore}{\kern0pt}Sat}\ {\isacharparenleft}{\kern0pt}\isaconst{rga{\isachardot}{\kern0pt}mkOrS}\ \isavar{a}\ \isavar{b}{\isacharparenright}{\kern0pt}\ \isavar{e}{\isasymrbrakk}\ {\isasymLongrightarrow}\ \isavar{{\isasymGamma}}\ {\isasymturnstile}\ \isaconst{zsx{\isacharunderscore}{\kern0pt}Sat}\ \isavar{a}\ \isavar{e}\ \isactrlbold {\isasymor}\ \isaconst{zsx{\isacharunderscore}{\kern0pt}Sat}\ \isavar{b}\ \isavar{e}\isasep\isanewline%
}%
\SNIP{Hybrids-Paper-Statements:thm:zsx-inv-Or-2}{%
{\isasymlbrakk}\isavar{{\isasymGamma}}\ {\isasymturnstile}\ \isavar{a}\ \isactrlbold N{\isacharsemicolon}{\kern0pt}\ \isavar{{\isasymGamma}}\ {\isasymturnstile}\ \isavar{b}\ \isactrlbold N{\isacharsemicolon}{\kern0pt}\ \isaconst{wft}\ \isavar{a}{\isacharsemicolon}{\kern0pt}\ \isaconst{wft}\ \isavar{b}{\isacharsemicolon}{\kern0pt}\ \isafree{W}\ \isavar{e}{\isacharsemicolon}{\kern0pt}\ \isavar{{\isasymGamma}}\ {\isasymturnstile}\ \isaconst{zsx{\isacharunderscore}{\kern0pt}Sat}\ \isavar{a}\ \isavar{e}\ \isactrlbold {\isasymor}\ \isaconst{zsx{\isacharunderscore}{\kern0pt}Sat}\ \isavar{b}\ \isavar{e}{\isasymrbrakk}\ {\isasymLongrightarrow}\ \isavar{{\isasymGamma}}\ {\isasymturnstile}\ \isaconst{zsx{\isacharunderscore}{\kern0pt}Sat}\ {\isacharparenleft}{\kern0pt}\isaconst{rga{\isachardot}{\kern0pt}mkOrS}\ \isavar{a}\ \isavar{b}{\isacharparenright}{\kern0pt}\ \isavar{e}\isasep\isanewline%
}%
\SNIP{Hybrids-Paper-Statements:thm:zsx-inv-Or-3}{%
{\isasymlbrakk}\isavar{{\isasymGamma}}\ {\isasymturnstile}\ \isavar{a}\ \isactrlbold N{\isacharsemicolon}{\kern0pt}\ \isavar{{\isasymGamma}}\ {\isasymturnstile}\ \isavar{b}\ \isactrlbold N{\isacharsemicolon}{\kern0pt}\ \isaconst{wft}\ \isavar{a}{\isacharsemicolon}{\kern0pt}\ \isaconst{wft}\ \isavar{b}{\isacharsemicolon}{\kern0pt}\ \isafree{W}\ \isavar{e}{\isacharsemicolon}{\kern0pt}\ \isavar{{\isasymGamma}}\ {\isasymturnstile}\ \isactrlbold {\isasymnot}\isaconst{zsx{\isacharunderscore}{\kern0pt}Sat}\ {\isacharparenleft}{\kern0pt}\isaconst{rga{\isachardot}{\kern0pt}mkOrS}\ \isavar{a}\ \isavar{b}{\isacharparenright}{\kern0pt}\ \isavar{e}{\isasymrbrakk}\ {\isasymLongrightarrow}\ \isavar{{\isasymGamma}}\ {\isasymturnstile}\ \isactrlbold {\isasymnot}\isaconst{zsx{\isacharunderscore}{\kern0pt}Sat}\ \isavar{a}\ \isavar{e}\isasep\isanewline%
}%
\SNIP{Hybrids-Paper-Statements:thm:zsx-inv-Or-4}{%
{\isasymlbrakk}\isavar{{\isasymGamma}}\ {\isasymturnstile}\ \isavar{a}\ \isactrlbold N{\isacharsemicolon}{\kern0pt}\ \isavar{{\isasymGamma}}\ {\isasymturnstile}\ \isavar{b}\ \isactrlbold N{\isacharsemicolon}{\kern0pt}\ \isaconst{wft}\ \isavar{a}{\isacharsemicolon}{\kern0pt}\ \isaconst{wft}\ \isavar{b}{\isacharsemicolon}{\kern0pt}\ \isafree{W}\ \isavar{e}{\isacharsemicolon}{\kern0pt}\ \isavar{{\isasymGamma}}\ {\isasymturnstile}\ \isactrlbold {\isasymnot}\isaconst{zsx{\isacharunderscore}{\kern0pt}Sat}\ {\isacharparenleft}{\kern0pt}\isaconst{rga{\isachardot}{\kern0pt}mkOrS}\ \isavar{a}\ \isavar{b}{\isacharparenright}{\kern0pt}\ \isavar{e}{\isasymrbrakk}\ {\isasymLongrightarrow}\ \isavar{{\isasymGamma}}\ {\isasymturnstile}\ \isactrlbold {\isasymnot}\isaconst{zsx{\isacharunderscore}{\kern0pt}Sat}\ \isavar{b}\ \isavar{e}\isasep\isanewline%
}%
\SNIP{Hybrids-Paper-Statements:thm:zsx-inv-Or-5}{%
{\isasymlbrakk}\isavar{{\isasymGamma}}\ {\isasymturnstile}\ \isavar{a}\ \isactrlbold N{\isacharsemicolon}{\kern0pt}\ \isavar{{\isasymGamma}}\ {\isasymturnstile}\ \isavar{b}\ \isactrlbold N{\isacharsemicolon}{\kern0pt}\ \isaconst{wft}\ \isavar{a}{\isacharsemicolon}{\kern0pt}\ \isaconst{wft}\ \isavar{b}{\isacharsemicolon}{\kern0pt}\ \isafree{W}\ \isavar{e}{\isacharsemicolon}{\kern0pt}\ \isavar{{\isasymGamma}}\ {\isasymturnstile}\ \isactrlbold {\isasymnot}\isaconst{zsx{\isacharunderscore}{\kern0pt}Sat}\ \isavar{a}\ \isavar{e}{\isacharsemicolon}{\kern0pt}\ \isavar{{\isasymGamma}}\ {\isasymturnstile}\ \isactrlbold {\isasymnot}\isaconst{zsx{\isacharunderscore}{\kern0pt}Sat}\ \isavar{b}\ \isavar{e}{\isasymrbrakk}\ {\isasymLongrightarrow}\ \isavar{{\isasymGamma}}\ {\isasymturnstile}\ \isactrlbold {\isasymnot}\isaconst{zsx{\isacharunderscore}{\kern0pt}Sat}\ {\isacharparenleft}{\kern0pt}\isaconst{rga{\isachardot}{\kern0pt}mkOrS}\ \isavar{a}\ \isavar{b}{\isacharparenright}{\kern0pt}\ \isavar{e}}%
}%
\SNIP{Hybrids-Paper-Statements:thm:zsx-unf-0}{%
\isakeywordONE{thm}\isamarkupfalse%
\ zsx{\isacharunderscore}{\kern0pt}unf%
\isanewline%
}%
\SNIP{Hybrids-Paper-Statements:thm:zsx-unf-1}{%
\isa{{\isasymlbrakk}\isafree{W}\ \isavar{c}{\isacharsemicolon}{\kern0pt}\ \isafree{W}\ \isavar{e}{\isacharsemicolon}{\kern0pt}\ \isavar{{\isasymGamma}}\ {\isasymturnstile}\ \isaconst{zsx{\isacharunderscore}{\kern0pt}cl}\ \isavar{c}\ \isavar{e}{\isasymrbrakk}\ {\isasymLongrightarrow}\ \isavar{{\isasymGamma}}\ {\isasymturnstile}\ \isaconst{zsx{\isacharunderscore}{\kern0pt}Sat}\ \isavar{c}\ \isavar{e}\isasep\isanewline%
}%
\SNIP{Hybrids-Paper-Statements:thm:zsx-unf-2}{%
{\isasymlbrakk}\isafree{W}\ \isavar{c}{\isacharsemicolon}{\kern0pt}\ \isafree{W}\ \isavar{e}{\isacharsemicolon}{\kern0pt}\ \isavar{{\isasymGamma}}\ {\isasymturnstile}\ \isaconst{zsx{\isacharunderscore}{\kern0pt}Sat}\ \isavar{c}\ \isavar{e}{\isasymrbrakk}\ {\isasymLongrightarrow}\ \isavar{{\isasymGamma}}\ {\isasymturnstile}\ \isaconst{zsx{\isacharunderscore}{\kern0pt}cl}\ \isavar{c}\ \isavar{e}\isasep\isanewline%
}%
\SNIP{Hybrids-Paper-Statements:thm:zsx-unf-3}{%
{\isasymlbrakk}\isafree{W}\ \isavar{c}{\isacharsemicolon}{\kern0pt}\ \isafree{W}\ \isavar{e}{\isacharsemicolon}{\kern0pt}\ \isavar{{\isasymGamma}}\ {\isasymturnstile}\ \isactrlbold {\isasymnot}\isaconst{zsx{\isacharunderscore}{\kern0pt}Sat}\ \isavar{c}\ \isavar{e}{\isasymrbrakk}\ {\isasymLongrightarrow}\ \isavar{{\isasymGamma}}\ {\isasymturnstile}\ \isactrlbold {\isasymnot}\isaconst{zsx{\isacharunderscore}{\kern0pt}cl}\ \isavar{c}\ \isavar{e}\isasep\isanewline%
}%
\SNIP{Hybrids-Paper-Statements:thm:zsx-unf-4}{%
{\isasymlbrakk}\isafree{W}\ \isavar{c}{\isacharsemicolon}{\kern0pt}\ \isafree{W}\ \isavar{e}{\isacharsemicolon}{\kern0pt}\ \isavar{{\isasymGamma}}\ {\isasymturnstile}\ \isactrlbold {\isasymnot}\isaconst{zsx{\isacharunderscore}{\kern0pt}cl}\ \isavar{c}\ \isavar{e}{\isasymrbrakk}\ {\isasymLongrightarrow}\ \isavar{{\isasymGamma}}\ {\isasymturnstile}\ \isactrlbold {\isasymnot}\isaconst{zsx{\isacharunderscore}{\kern0pt}Sat}\ \isavar{c}\ \isavar{e}}%
}%
\SNIP{Hybrids-Paper-Statements:context:kur-fo-rec-0}{%
\isakeywordONE{context}\isamarkupfalse%
\ kur{\isacharunderscore}{\kern0pt}fo{\isacharunderscore}{\kern0pt}rec%
}%
\SNIP{Hybrids-Paper-Statements:thm:cz-Sat-Eq-0}{%
\isakeywordONE{thm}\isamarkupfalse%
\ cz{\isacharunderscore}{\kern0pt}Sat{\isacharunderscore}{\kern0pt}Eq%
\isanewline%
}%
\SNIP{Hybrids-Paper-Statements:thm:cz-Sat-Eq-1}{%
\isa{{\isasymlbrakk}\isaconst{wfcW}\ \isafree{W}\ \isavar{{\isasymGamma}}{\isacharsemicolon}{\kern0pt}\ \isavar{{\isasymGamma}}\ {\isasymturnstile}\ \isavar{i}\ \isactrlbold N{\isacharsemicolon}{\kern0pt}\ \isavar{{\isasymGamma}}\ {\isasymturnstile}\ \isavar{j}\ \isactrlbold N{\isacharsemicolon}{\kern0pt}\ \isaconst{wft}\ \isavar{i}{\isacharsemicolon}{\kern0pt}\ \isaconst{wft}\ \isavar{j}{\isacharsemicolon}{\kern0pt}\ \isavar{{\isasymGamma}}\ {\isasymturnstile}\ \isafree{sS}\ \isavar{e}{\isasymrbrakk}\ {\isasymLongrightarrow}\ \isaconst{zsx{\isacharunderscore}{\kern0pt}bic}\ \isavar{{\isasymGamma}}\ {\isacharparenleft}{\kern0pt}\isaconst{kst{\isachardot}{\kern0pt}zsx{\isacharunderscore}{\kern0pt}Sat}\ {\isacharparenleft}{\kern0pt}\isaconst{rga{\isachardot}{\kern0pt}mkEqS}\ {\isacharparenleft}{\kern0pt}\isaconst{rga{\isachardot}{\kern0pt}zsx{\isacharunderscore}{\kern0pt}vc}\ \isavar{i}{\isacharparenright}{\kern0pt}\ {\isacharparenleft}{\kern0pt}\isaconst{rga{\isachardot}{\kern0pt}zsx{\isacharunderscore}{\kern0pt}vc}\ \isavar{j}{\isacharparenright}{\kern0pt}{\isacharparenright}{\kern0pt}\ \isavar{e}{\isacharparenright}{\kern0pt}\ {\isacharparenleft}{\kern0pt}\isafree{sEq}\ {\isacharparenleft}{\kern0pt}\isaconst{kfe{\isachardot}{\kern0pt}prj}\ \isavar{i}\ \isavar{e}{\isacharparenright}{\kern0pt}\ {\isacharparenleft}{\kern0pt}\isaconst{kfe{\isachardot}{\kern0pt}prj}\ \isavar{j}\ \isavar{e}{\isacharparenright}{\kern0pt}{\isacharparenright}{\kern0pt}}%
}%
\SNIP{Hybrids-Paper-Statements:thm:zsx-At-dec-0}{%
\isakeywordONE{thm}\isamarkupfalse%
\ zsx{\isacharunderscore}{\kern0pt}At{\isacharunderscore}{\kern0pt}dec%
\isanewline%
}%
\SNIP{Hybrids-Paper-Statements:thm:zsx-At-dec-1}{%
\isa{{\isasymlbrakk}\isaconst{wfcW}\ \isafree{W}\ \isavar{{\isasymGamma}}{\isacharsemicolon}{\kern0pt}\ \isavar{{\isasymGamma}}\ {\isasymturnstile}\ \isavar{c}\ \isactrlbold N{\isacharsemicolon}{\kern0pt}\ \isaconst{wft}\ \isavar{c}{\isacharsemicolon}{\kern0pt}\ \isavar{{\isasymGamma}}\ {\isasymturnstile}\ \isafree{sS}\ \isavar{e}{\isasymrbrakk}\ {\isasymLongrightarrow}\ \isavar{{\isasymGamma}}\ {\isasymturnstile}\ \isaconst{zsx{\isacharunderscore}{\kern0pt}At}\ \isavar{c}\ \isavar{e}\ \isactrlbold B}%
}%
\SNIP{Hybrids-Paper-Statements:context:fo-struct-ren-0}{%
\isakeywordONE{context}\isamarkupfalse%
\ fo{\isacharunderscore}{\kern0pt}struct{\isacharunderscore}{\kern0pt}ren%
}%
\SNIP{Hybrids-Paper-Statements:thm:cz-arm-allE-0}{%
\isakeywordONE{thm}\isamarkupfalse%
\ cz{\isacharunderscore}{\kern0pt}arm{\isacharunderscore}{\kern0pt}allE%
\isanewline%
}%
\SNIP{Hybrids-Paper-Statements:thm:cz-arm-allE-1}{%
\isa{\isaconst{rga{\isachardot}{\kern0pt}cz{\isacharunderscore}{\kern0pt}allE{\isacharunderscore}{\kern0pt}reads}\ \isavar{AE}\ {\isasymLongrightarrow}\ \isaconst{gfold{\isacharunderscore}{\kern0pt}snd}\ \isavar{Gk}\ \isaconst{cz{\isacharunderscore}{\kern0pt}NT}\ \isavar{Dt}\ \isavar{AE}}%
}%
\SNIP{Hybrids-Paper-Statements:thm:cz-arm-allI-0}{%
\isakeywordONE{thm}\isamarkupfalse%
\ cz{\isacharunderscore}{\kern0pt}arm{\isacharunderscore}{\kern0pt}allI%
\isanewline%
}%
\SNIP{Hybrids-Paper-Statements:thm:cz-arm-allI-1}{%
\isa{\isaconst{rga{\isachardot}{\kern0pt}cz{\isacharunderscore}{\kern0pt}allI{\isacharunderscore}{\kern0pt}reads}\ \isavar{AI}\ {\isasymLongrightarrow}\ \isaconst{gfold{\isacharunderscore}{\kern0pt}snd}\ \isavar{Gk}\ \isaconst{cz{\isacharunderscore}{\kern0pt}NT}\ \isavar{Dt}\ \isavar{AI}}%
}%
\SNIP{Hybrids-Paper-Statements:thm:cz-arm-exE-0}{%
\isakeywordONE{thm}\isamarkupfalse%
\ cz{\isacharunderscore}{\kern0pt}arm{\isacharunderscore}{\kern0pt}exE%
\isanewline%
}%
\SNIP{Hybrids-Paper-Statements:thm:cz-arm-exE-1}{%
\isa{\isaconst{gfold{\isacharunderscore}{\kern0pt}snd}\ \isavar{Gk}\ \isaconst{cz{\isacharunderscore}{\kern0pt}NT}\ \isavar{Dt}\ \isaconst{rga{\isachardot}{\kern0pt}cz{\isacharunderscore}{\kern0pt}exEIdx}}%
}%
\SNIP{Hybrids-Paper-Statements:thm:cz-arm-exI-0}{%
\isakeywordONE{thm}\isamarkupfalse%
\ cz{\isacharunderscore}{\kern0pt}arm{\isacharunderscore}{\kern0pt}exI%
\isanewline%
}%
\SNIP{Hybrids-Paper-Statements:thm:cz-arm-exI-1}{%
\isa{\isaconst{gfold{\isacharunderscore}{\kern0pt}snd}\ \isavar{Gk}\ \isaconst{cz{\isacharunderscore}{\kern0pt}NT}\ \isavar{Dt}\ \isaconst{rga{\isachardot}{\kern0pt}cz{\isacharunderscore}{\kern0pt}exIIdx}}%
}%
\SNIP{Hybrids-Paper-Statements:thm:cz-arm-ren-0}{%
\isakeywordONE{thm}\isamarkupfalse%
\ cz{\isacharunderscore}{\kern0pt}arm{\isacharunderscore}{\kern0pt}ren%
\isanewline%
}%
\SNIP{Hybrids-Paper-Statements:thm:cz-arm-ren-1}{%
\isa{\isaconst{gfold{\isacharunderscore}{\kern0pt}snd}\ \isavar{Gk}\ \isaconst{cz{\isacharunderscore}{\kern0pt}NT}\ \isavar{Dt}\ \isaconst{rga{\isachardot}{\kern0pt}cz{\isacharunderscore}{\kern0pt}renIdx}}%
}%
\SNIP{Hybrids-Paper-Statements:context:cz-zfa+2-0}{%
\isakeywordONE{context}\isamarkupfalse%
\ cz{\isacharunderscore}{\kern0pt}zfa%
}%
\SNIP{Hybrids-Paper-Statements:thm:cz-arm-axAC-0}{%
\isakeywordONE{thm}\isamarkupfalse%
\ cz{\isacharunderscore}{\kern0pt}arm{\isacharunderscore}{\kern0pt}axAC%
\isanewline%
}%
\SNIP{Hybrids-Paper-Statements:thm:cz-arm-axAC-1}{%
\isa{\isaconst{gfold{\isacharunderscore}{\kern0pt}snd}\ \isavar{Gk}\ \isaconst{kst{\isachardot}{\kern0pt}cz{\isacharunderscore}{\kern0pt}NT}\ \isavar{Dt}\ {\isacharparenleft}{\kern0pt}\isaconst{rga{\isachardot}{\kern0pt}cz{\isacharunderscore}{\kern0pt}axIdx}\ {\isacharparenleft}{\kern0pt}\isaconst{zf{\isacharunderscore}{\kern0pt}syntax{\isachardot}{\kern0pt}zf{\isacharunderscore}{\kern0pt}ac}\ {\isasymlbrace}\isaconst{roNot}{\isasymrbrace}\ {\isasymlbrace}\isaconst{roOr}{\isasymrbrace}\ {\isasymlbrace}\isaconst{roEq}{\isasymrbrace}\ {\isadigit{1}}{\isadigit{0}}\ {\isadigit{1}}{\isadigit{1}}{\isacharparenright}{\kern0pt}{\isacharparenright}{\kern0pt}}%
}%
\SNIP{Hybrids-Paper-Statements:thm:cz-arm-axExt-0}{%
\isakeywordONE{thm}\isamarkupfalse%
\ cz{\isacharunderscore}{\kern0pt}arm{\isacharunderscore}{\kern0pt}axExt%
\isanewline%
}%
\SNIP{Hybrids-Paper-Statements:thm:cz-arm-axExt-1}{%
\isa{\isaconst{gfold{\isacharunderscore}{\kern0pt}snd}\ \isavar{Gk}\ \isaconst{kst{\isachardot}{\kern0pt}cz{\isacharunderscore}{\kern0pt}NT}\ \isavar{Dt}\ {\isacharparenleft}{\kern0pt}\isaconst{rga{\isachardot}{\kern0pt}cz{\isacharunderscore}{\kern0pt}axIdx}\ {\isacharparenleft}{\kern0pt}\isaconst{zf{\isacharunderscore}{\kern0pt}syntax{\isachardot}{\kern0pt}zf{\isacharunderscore}{\kern0pt}ext}\ {\isasymlbrace}\isaconst{roNot}{\isasymrbrace}\ {\isasymlbrace}\isaconst{roOr}{\isasymrbrace}\ {\isasymlbrace}\isaconst{roEq}{\isasymrbrace}\ {\isadigit{1}}{\isadigit{0}}\ {\isadigit{1}}{\isadigit{1}}{\isacharparenright}{\kern0pt}{\isacharparenright}{\kern0pt}}%
}%
\SNIP{Hybrids-Paper-Statements:thm:cz-arm-axFound-0}{%
\isakeywordONE{thm}\isamarkupfalse%
\ cz{\isacharunderscore}{\kern0pt}arm{\isacharunderscore}{\kern0pt}axFound%
\isanewline%
}%
\SNIP{Hybrids-Paper-Statements:thm:cz-arm-axFound-1}{%
\isa{\isaconst{gfold{\isacharunderscore}{\kern0pt}snd}\ \isavar{Gk}\ \isaconst{kst{\isachardot}{\kern0pt}cz{\isacharunderscore}{\kern0pt}NT}\ \isavar{Dt}\ {\isacharparenleft}{\kern0pt}\isaconst{rga{\isachardot}{\kern0pt}cz{\isacharunderscore}{\kern0pt}axIdx}\ {\isacharparenleft}{\kern0pt}\isaconst{zf{\isacharunderscore}{\kern0pt}syntax{\isachardot}{\kern0pt}zf{\isacharunderscore}{\kern0pt}found}\ {\isasymlbrace}\isaconst{roNot}{\isasymrbrace}\ {\isasymlbrace}\isaconst{roOr}{\isasymrbrace}\ {\isadigit{1}}{\isadigit{0}}\ {\isadigit{1}}{\isadigit{1}}{\isacharparenright}{\kern0pt}{\isacharparenright}{\kern0pt}}%
}%
\SNIP{Hybrids-Paper-Statements:thm:cz-arm-axPair-0}{%
\isakeywordONE{thm}\isamarkupfalse%
\ cz{\isacharunderscore}{\kern0pt}arm{\isacharunderscore}{\kern0pt}axPair%
\isanewline%
}%
\SNIP{Hybrids-Paper-Statements:thm:cz-arm-axPair-1}{%
\isa{\isaconst{gfold{\isacharunderscore}{\kern0pt}snd}\ \isavar{Gk}\ \isaconst{kst{\isachardot}{\kern0pt}cz{\isacharunderscore}{\kern0pt}NT}\ \isavar{Dt}\ {\isacharparenleft}{\kern0pt}\isaconst{rga{\isachardot}{\kern0pt}cz{\isacharunderscore}{\kern0pt}axIdx}\ {\isacharparenleft}{\kern0pt}\isaconst{zf{\isacharunderscore}{\kern0pt}syntax{\isachardot}{\kern0pt}zf{\isacharunderscore}{\kern0pt}pair}\ {\isasymlbrace}\isaconst{roNot}{\isasymrbrace}\ {\isasymlbrace}\isaconst{roOr}{\isasymrbrace}\ {\isasymlbrace}\isaconst{roEq}{\isasymrbrace}\ {\isadigit{1}}{\isadigit{0}}\ {\isadigit{1}}{\isadigit{1}}{\isacharparenright}{\kern0pt}{\isacharparenright}{\kern0pt}}%
}%
\SNIP{Hybrids-Paper-Statements:thm:cz-arm-axPow-0}{%
\isakeywordONE{thm}\isamarkupfalse%
\ cz{\isacharunderscore}{\kern0pt}arm{\isacharunderscore}{\kern0pt}axPow%
\isanewline%
}%
\SNIP{Hybrids-Paper-Statements:thm:cz-arm-axPow-1}{%
\isa{\isaconst{gfold{\isacharunderscore}{\kern0pt}snd}\ \isavar{Gk}\ \isaconst{kst{\isachardot}{\kern0pt}cz{\isacharunderscore}{\kern0pt}NT}\ \isavar{Dt}\ {\isacharparenleft}{\kern0pt}\isaconst{rga{\isachardot}{\kern0pt}cz{\isacharunderscore}{\kern0pt}axIdx}\ {\isacharparenleft}{\kern0pt}\isaconst{zf{\isacharunderscore}{\kern0pt}syntax{\isachardot}{\kern0pt}zf{\isacharunderscore}{\kern0pt}pow}\ {\isasymlbrace}\isaconst{roNot}{\isasymrbrace}\ {\isasymlbrace}\isaconst{roOr}{\isasymrbrace}\ {\isadigit{1}}{\isadigit{0}}\ {\isadigit{1}}{\isadigit{1}}{\isacharparenright}{\kern0pt}{\isacharparenright}{\kern0pt}}%
}%
\SNIP{Hybrids-Paper-Statements:thm:cz-arm-axRep-0}{%
\isakeywordONE{thm}\isamarkupfalse%
\ cz{\isacharunderscore}{\kern0pt}arm{\isacharunderscore}{\kern0pt}axRep%
\isanewline%
}%
\SNIP{Hybrids-Paper-Statements:thm:cz-arm-axRep-1}{%
\isa{\isaconst{gfold{\isacharunderscore}{\kern0pt}snd}\ \isavar{Gk}\ \isaconst{kst{\isachardot}{\kern0pt}cz{\isacharunderscore}{\kern0pt}NT}\ \isavar{Dt}\ \isaconst{rga{\isachardot}{\kern0pt}cz{\isacharunderscore}{\kern0pt}axRepIdx}}%
}%
\SNIP{Hybrids-Paper-Statements:thm:cz-arm-axRepS-0}{%
\isakeywordONE{thm}\isamarkupfalse%
\ cz{\isacharunderscore}{\kern0pt}arm{\isacharunderscore}{\kern0pt}axRepS%
\isanewline%
}%
\SNIP{Hybrids-Paper-Statements:thm:cz-arm-axRepS-1}{%
\isa{\isaconst{gfold{\isacharunderscore}{\kern0pt}snd}\ \isavar{Gk}\ \isaconst{kst{\isachardot}{\kern0pt}cz{\isacharunderscore}{\kern0pt}NT}\ \isavar{Dt}\ \isaconst{rga{\isachardot}{\kern0pt}cz{\isacharunderscore}{\kern0pt}axRepSIdx}}%
}%
\SNIP{Hybrids-Paper-Statements:thm:cz-arm-axSepS-0}{%
\isakeywordONE{thm}\isamarkupfalse%
\ cz{\isacharunderscore}{\kern0pt}arm{\isacharunderscore}{\kern0pt}axSepS%
\isanewline%
}%
\SNIP{Hybrids-Paper-Statements:thm:cz-arm-axSepS-1}{%
\isa{\isaconst{gfold{\isacharunderscore}{\kern0pt}snd}\ \isavar{Gk}\ \isaconst{kst{\isachardot}{\kern0pt}cz{\isacharunderscore}{\kern0pt}NT}\ \isavar{Dt}\ \isaconst{rga{\isachardot}{\kern0pt}cz{\isacharunderscore}{\kern0pt}axSepSIdx}}%
}%
\SNIP{Hybrids-Paper-Statements:thm:cz-arm-axUnion-0}{%
\isakeywordONE{thm}\isamarkupfalse%
\ cz{\isacharunderscore}{\kern0pt}arm{\isacharunderscore}{\kern0pt}axUnion%
\isanewline%
}%
\SNIP{Hybrids-Paper-Statements:thm:cz-arm-axUnion-1}{%
\isa{\isaconst{gfold{\isacharunderscore}{\kern0pt}snd}\ \isavar{Gk}\ \isaconst{kst{\isachardot}{\kern0pt}cz{\isacharunderscore}{\kern0pt}NT}\ \isavar{Dt}\ {\isacharparenleft}{\kern0pt}\isaconst{rga{\isachardot}{\kern0pt}cz{\isacharunderscore}{\kern0pt}axIdx}\ {\isacharparenleft}{\kern0pt}\isaconst{zf{\isacharunderscore}{\kern0pt}syntax{\isachardot}{\kern0pt}zf{\isacharunderscore}{\kern0pt}union}\ {\isasymlbrace}\isaconst{roNot}{\isasymrbrace}\ {\isasymlbrace}\isaconst{roOr}{\isasymrbrace}\ {\isadigit{1}}{\isadigit{0}}\ {\isadigit{1}}{\isadigit{1}}{\isacharparenright}{\kern0pt}{\isacharparenright}{\kern0pt}}%
}%
\SNIP{Hybrids-Paper-Statements:thm:cz-rep-Sat-0}{%
\isakeywordONE{thm}\isamarkupfalse%
\ cz{\isacharunderscore}{\kern0pt}rep{\isacharunderscore}{\kern0pt}Sat%
\isanewline%
}%
\SNIP{Hybrids-Paper-Statements:thm:cz-rep-Sat-1}{%
\isa{{\isasymlbrakk}\isaconst{wfcW}\ \isafree{W}\ \isavar{{\isasymGamma}}{\isacharsemicolon}{\kern0pt}\ \isavar{{\isasymGamma}}\ {\isasymturnstile}\ \isavar{h}\ \isactrlbold N{\isacharsemicolon}{\kern0pt}\ \isaconst{wft}\ \isavar{h}{\isacharsemicolon}{\kern0pt}\ \isavar{{\isasymGamma}}\ {\isasymturnstile}\ \isafree{sS}\ \isavar{e}{\isacharsemicolon}{\kern0pt}\ {\isasymAnd}\isabound{j}{\isachardot}{\kern0pt}\ \isavar{{\isasymGamma}}\ {\isasymturnstile}\ \isavar{H}\ \isabound{j}\ \isactrlbold N{\isacharsemicolon}{\kern0pt}\ {\isasymAnd}\isabound{j}{\isachardot}{\kern0pt}\ \isaconst{wft}\ {\isacharparenleft}{\kern0pt}\isavar{H}\ \isabound{j}{\isacharparenright}{\kern0pt}{\isacharsemicolon}{\kern0pt}\ {\isasymAnd}\isabound{j}{\isachardot}{\kern0pt}\ \isavar{{\isasymGamma}}\ {\isasymturnstile}\ \isavar{X}\ \isabound{j}\ \isactrlbold N{\isacharsemicolon}{\kern0pt}\ {\isasymAnd}\isabound{j}{\isachardot}{\kern0pt}\ \isaconst{wft}\ {\isacharparenleft}{\kern0pt}\isavar{X}\ \isabound{j}{\isacharparenright}{\kern0pt}{\isacharsemicolon}{\kern0pt}\ {\isasymAnd}\isabound{j}{\isachardot}{\kern0pt}\ \isavar{{\isasymGamma}}\ {\isasymturnstile}\ \isavar{X}\ \isabound{j}\ \isactrlbold {\isacharequal}{\kern0pt}\ \isaconst{rga{\isachardot}{\kern0pt}zrn{\isacharunderscore}{\kern0pt}iRen}\ {\isacharparenleft}{\kern0pt}\isaconst{rga{\isachardot}{\kern0pt}zrn{\isacharunderscore}{\kern0pt}mk}\ {\isacharparenleft}{\kern0pt}\isactrlbold n{\isadigit{1}}{\isacharparenright}{\kern0pt}\ {\isacharparenleft}{\kern0pt}\isactrlbold S\ \isactrlbold {\isadigit{0}}{\isacharparenright}{\kern0pt}\ {\isacharparenleft}{\kern0pt}\isactrlbold n\isaconst{Suc}\ {\isacharparenleft}{\kern0pt}\isaconst{cz{\isacharunderscore}{\kern0pt}rb}\ \isabound{j}{\isacharparenright}{\kern0pt}{\isacharparenright}{\kern0pt}\ {\isacharparenleft}{\kern0pt}\isactrlbold n{\isadigit{5}}{\isacharparenright}{\kern0pt}{\isacharparenright}{\kern0pt}\ \isavar{h}{\isacharsemicolon}{\kern0pt}\ {\isasymAnd}\isabound{j}{\isachardot}{\kern0pt}\ \isavar{{\isasymGamma}}\ {\isasymturnstile}\ \isavar{H}\ \isabound{j}\ \isactrlbold {\isacharequal}{\kern0pt}\ \isaconst{rga{\isachardot}{\kern0pt}zrn{\isacharunderscore}{\kern0pt}iRen}\ {\isacharparenleft}{\kern0pt}\isaconst{rga{\isachardot}{\kern0pt}zrn{\isacharunderscore}{\kern0pt}mk}\ {\isacharparenleft}{\kern0pt}\isactrlbold n{\isadigit{0}}{\isacharparenright}{\kern0pt}\ {\isacharparenleft}{\kern0pt}\isactrlbold S\ \isactrlbold {\isadigit{0}}{\isacharparenright}{\kern0pt}\ {\isacharparenleft}{\kern0pt}\isactrlbold n\isaconst{cz{\isacharunderscore}{\kern0pt}ra}\ \isabound{j}{\isacharparenright}{\kern0pt}\ {\isacharparenleft}{\kern0pt}\isactrlbold n{\isadigit{0}}{\isacharparenright}{\kern0pt}{\isacharparenright}{\kern0pt}\ {\isacharparenleft}{\kern0pt}\isavar{X}\ \isabound{j}{\isacharparenright}{\kern0pt}{\isasymrbrakk}\ {\isasymLongrightarrow}\ \isavar{{\isasymGamma}}\ {\isasymturnstile}\ \isaconst{kst{\isachardot}{\kern0pt}zsx{\isacharunderscore}{\kern0pt}Sat}\ {\isacharparenleft}{\kern0pt}\isaconst{rga{\isachardot}{\kern0pt}cz{\isacharunderscore}{\kern0pt}tcode}\ \isaconst{cz{\isacharunderscore}{\kern0pt}repT}\ \isavar{H}{\isacharparenright}{\kern0pt}\ \isavar{e}}%
}%
\SNIP{Hybrids-Paper-Statements:thm:cz-strict-arms-0}{%
\isakeywordONE{thm}\isamarkupfalse%
\ cz{\isacharunderscore}{\kern0pt}strict{\isacharunderscore}{\kern0pt}arms%
\isanewline%
}%
\SNIP{Hybrids-Paper-Statements:thm:cz-strict-arms-1}{%
\isa{{\isasymlbrakk}{\isasymAnd}\isabound{E}\ \isabound{Dt}{\isachardot}{\kern0pt}\ \isabound{E}\ {\isasymin}\ \isaconst{set}\ \isavar{Xs}\ {\isasymLongrightarrow}\ \isaconst{gfold{\isacharunderscore}{\kern0pt}snd}\ \isavar{Gk}\ \isaconst{kst{\isachardot}{\kern0pt}cz{\isacharunderscore}{\kern0pt}NT}\ \isabound{Dt}\ \isabound{E}{\isacharsemicolon}{\kern0pt}\ \isavar{E}\ {\isasymin}\ \isaconst{set}\ {\isacharparenleft}{\kern0pt}\isaconst{map}\ \isaconst{rga{\isachardot}{\kern0pt}cz{\isacharunderscore}{\kern0pt}sgIdx}\ \isavar{Xs}{\isacharparenright}{\kern0pt}{\isasymrbrakk}\ {\isasymLongrightarrow}\ \isaconst{gfold{\isacharunderscore}{\kern0pt}snd}\ \isavar{Gk}\ \isaconst{kst{\isachardot}{\kern0pt}cz{\isacharunderscore}{\kern0pt}NT}\ \isavar{Dt}\ \isavar{E}}%
}%
\SNIP{Hybrids-Paper-Statements:thm:cz-tbl17X-arms-0}{%
\isakeywordONE{thm}\isamarkupfalse%
\ cz{\isacharunderscore}{\kern0pt}tbl{\isadigit{1}}{\isadigit{7}}X{\isacharunderscore}{\kern0pt}arms%
\isanewline%
}%
\SNIP{Hybrids-Paper-Statements:thm:cz-tbl17X-arms-1}{%
\isa{\isavar{E}\ {\isasymin}\ \isaconst{set}\ \isaconst{rga{\isachardot}{\kern0pt}cz{\isacharunderscore}{\kern0pt}tbl{\isadigit{1}}{\isadigit{7}}X}\ {\isasymLongrightarrow}\ \isaconst{gfold{\isacharunderscore}{\kern0pt}snd}\ \isavar{Gk}\ \isaconst{kst{\isachardot}{\kern0pt}cz{\isacharunderscore}{\kern0pt}NT}\ \isavar{Dt}\ \isavar{E}}%
}%
\SNIP{Hybrids-Paper-Statements:thm:cz-tblFinX-arms-0}{%
\isakeywordONE{thm}\isamarkupfalse%
\ cz{\isacharunderscore}{\kern0pt}tblFinX{\isacharunderscore}{\kern0pt}arms%
\isanewline%
}%
\SNIP{Hybrids-Paper-Statements:thm:cz-tblFinX-arms-1}{%
\isa{\isavar{E}\ {\isasymin}\ \isaconst{set}\ {\isacharparenleft}{\kern0pt}{\isacharparenleft}{\kern0pt}\isaconst{rga{\isachardot}{\kern0pt}cz{\isacharunderscore}{\kern0pt}tbl{\isadigit{1}}{\isadigit{7}}X}\ {\isacharat}{\kern0pt}\ \isaconst{rga{\isachardot}{\kern0pt}cz{\isacharunderscore}{\kern0pt}axBlkFX}{\isacharparenright}{\kern0pt}\ {\isacharat}{\kern0pt}\ {\isacharbrackleft}{\kern0pt}\isaconst{rga{\isachardot}{\kern0pt}cz{\isacharunderscore}{\kern0pt}axIdx}\ {\isacharparenleft}{\kern0pt}\isaconst{zf{\isacharunderscore}{\kern0pt}syntax{\isachardot}{\kern0pt}zf{\isacharunderscore}{\kern0pt}ac}\ {\isasymlbrace}\isaconst{roNot}{\isasymrbrace}\ {\isasymlbrace}\isaconst{roOr}{\isasymrbrace}\ {\isasymlbrace}\isaconst{roEq}{\isasymrbrace}\ {\isadigit{1}}{\isadigit{0}}\ {\isadigit{1}}{\isadigit{1}}{\isacharparenright}{\kern0pt}{\isacharbrackright}{\kern0pt}{\isacharparenright}{\kern0pt}\ {\isasymLongrightarrow}\ \isaconst{gfold{\isacharunderscore}{\kern0pt}snd}\ \isavar{Gk}\ \isaconst{kst{\isachardot}{\kern0pt}cz{\isacharunderscore}{\kern0pt}NT}\ \isavar{Dt}\ \isavar{E}}%
}%
\SNIP{Hybrids-Paper-Statements:thm:gtgc-arms-fin-0}{%
\isakeywordONE{thm}\isamarkupfalse%
\ gtgc{\isacharunderscore}{\kern0pt}arms{\isacharunderscore}{\kern0pt}fin%
\isanewline%
}%
\SNIP{Hybrids-Paper-Statements:thm:gtgc-arms-fin-1}{%
\isa{{\isasymlbrakk}{\isasymAnd}\isabound{{\isasymDelta}}{\isachardot}{\kern0pt}\ \isaconst{wfcW}\ \isafree{W}\ \isabound{{\isasymDelta}}\ {\isasymLongrightarrow}\ \isabound{{\isasymDelta}}\ {\isasymturnstile}\ \isaconst{gz{\isacharunderscore}{\kern0pt}tr}\ {\isacharparenleft}{\kern0pt}\isaconst{zf{\isacharunderscore}{\kern0pt}syntax{\isachardot}{\kern0pt}zf{\isacharunderscore}{\kern0pt}inf}\ {\isasymlbrace}\isaconst{roNot}{\isasymrbrace}\ {\isasymlbrace}\isaconst{roOr}{\isasymrbrace}\ {\isasymlbrace}\isaconst{roEq}{\isasymrbrace}\ {\isadigit{1}}{\isadigit{0}}\ {\isadigit{1}}{\isadigit{1}}{\isacharparenright}{\kern0pt}{\isacharsemicolon}{\kern0pt}\ {\isasymAnd}\isabound{{\isasymphi}}{\isachardot}{\kern0pt}\ \isabound{{\isasymphi}}\ {\isasymin}\ \isaconst{set}\ \isavar{Ps}\ {\isasymLongrightarrow}\ \isaconst{zf{\isacharunderscore}{\kern0pt}syntax{\isachardot}{\kern0pt}zz{\isacharunderscore}{\kern0pt}zwf}\ {\isasymlbrace}\isaconst{roNot}{\isasymrbrace}\ {\isasymlbrace}\isaconst{roOr}{\isasymrbrace}\ {\isasymlbrace}\isaconst{roEq}{\isasymrbrace}\ {\isadigit{1}}{\isadigit{0}}\ {\isadigit{1}}{\isadigit{1}}\ \isabound{{\isasymphi}}\ {\isasymand}\ \isaconst{Syntax{\isacharunderscore}{\kern0pt}Term{\isachardot}{\kern0pt}closed}\ \isabound{{\isasymphi}}\ {\isasymand}\ {\isacharparenleft}{\kern0pt}{\isasymforall}\isabound{{\isasymDelta}}{\isachardot}{\kern0pt}\ \isaconst{wfcW}\ \isafree{W}\ \isabound{{\isasymDelta}}\ {\isasymlongrightarrow}\ \isabound{{\isasymDelta}}\ {\isasymturnstile}\ \isaconst{gz{\isacharunderscore}{\kern0pt}tr}\ \isabound{{\isasymphi}}{\isacharparenright}{\kern0pt}{\isacharsemicolon}{\kern0pt}\ \isavar{E}\ {\isasymin}\ \isaconst{set}\ {\isacharparenleft}{\kern0pt}{\isacharparenleft}{\kern0pt}{\isacharparenleft}{\kern0pt}\isaconst{rga{\isachardot}{\kern0pt}cz{\isacharunderscore}{\kern0pt}tbl{\isadigit{1}}{\isadigit{7}}X}\ {\isacharat}{\kern0pt}\ \isaconst{rga{\isachardot}{\kern0pt}cz{\isacharunderscore}{\kern0pt}axBlkX}{\isacharparenright}{\kern0pt}\ {\isacharat}{\kern0pt}\ {\isacharbrackleft}{\kern0pt}\isaconst{rga{\isachardot}{\kern0pt}cz{\isacharunderscore}{\kern0pt}axIdx}\ {\isacharparenleft}{\kern0pt}\isaconst{zf{\isacharunderscore}{\kern0pt}syntax{\isachardot}{\kern0pt}zf{\isacharunderscore}{\kern0pt}ac}\ {\isasymlbrace}\isaconst{roNot}{\isasymrbrace}\ {\isasymlbrace}\isaconst{roOr}{\isasymrbrace}\ {\isasymlbrace}\isaconst{roEq}{\isasymrbrace}\ {\isadigit{1}}{\isadigit{0}}\ {\isadigit{1}}{\isadigit{1}}{\isacharparenright}{\kern0pt}{\isacharbrackright}{\kern0pt}{\isacharparenright}{\kern0pt}\ {\isacharat}{\kern0pt}\ \isaconst{map}\ \isaconst{rga{\isachardot}{\kern0pt}cz{\isacharunderscore}{\kern0pt}axIdx}\ \isavar{Ps}{\isacharparenright}{\kern0pt}{\isasymrbrakk}\ {\isasymLongrightarrow}\ \isaconst{gfold{\isacharunderscore}{\kern0pt}snd}\ \isavar{Gk}\ \isaconst{kst{\isachardot}{\kern0pt}cz{\isacharunderscore}{\kern0pt}NT}\ \isavar{Dt}\ \isavar{E}}%
}%
\SNIP{Hybrids-Paper-Statements:context:kur-fo-nind-0}{%
\isakeywordONE{context}\isamarkupfalse%
\ kur{\isacharunderscore}{\kern0pt}fo{\isacharunderscore}{\kern0pt}nind%
}%
\SNIP{Hybrids-Paper-Statements:thm:cz-arm-axC-0}{%
\isakeywordONE{thm}\isamarkupfalse%
\ cz{\isacharunderscore}{\kern0pt}arm{\isacharunderscore}{\kern0pt}axC%
\isanewline%
}%
\SNIP{Hybrids-Paper-Statements:thm:cz-arm-axC-1}{%
\isa{{\isasymlbrakk}\isaconst{zf{\isacharunderscore}{\kern0pt}syntax{\isachardot}{\kern0pt}zz{\isacharunderscore}{\kern0pt}zwf}\ {\isasymlbrace}\isaconst{roNot}{\isasymrbrace}\ {\isasymlbrace}\isaconst{roOr}{\isasymrbrace}\ {\isasymlbrace}\isaconst{roEq}{\isasymrbrace}\ {\isadigit{1}}{\isadigit{0}}\ {\isadigit{1}}{\isadigit{1}}\ \isavar{{\isasymphi}}{\isacharsemicolon}{\kern0pt}\ \isaconst{Syntax{\isacharunderscore}{\kern0pt}Term{\isachardot}{\kern0pt}closed}\ \isavar{{\isasymphi}}{\isacharsemicolon}{\kern0pt}\ {\isasymAnd}\isabound{{\isasymDelta}}{\isachardot}{\kern0pt}\ \isaconst{wfcW}\ \isafree{W}\ \isabound{{\isasymDelta}}\ {\isasymLongrightarrow}\ \isabound{{\isasymDelta}}\ {\isasymturnstile}\ \isaconst{gz{\isacharunderscore}{\kern0pt}tr}\ \isavar{{\isasymphi}}{\isasymrbrakk}\ {\isasymLongrightarrow}\ \isaconst{gfold{\isacharunderscore}{\kern0pt}snd}\ \isavar{Gk}\ \isaconst{kst{\isachardot}{\kern0pt}cz{\isacharunderscore}{\kern0pt}NT}\ \isavar{Dt}\ {\isacharparenleft}{\kern0pt}\isaconst{rga{\isachardot}{\kern0pt}cz{\isacharunderscore}{\kern0pt}axIdx}\ \isavar{{\isasymphi}}{\isacharparenright}{\kern0pt}}%
}%
\SNIP{Hybrids-Paper-Statements:thm:cz-arm-axSep-0}{%
\isakeywordONE{thm}\isamarkupfalse%
\ cz{\isacharunderscore}{\kern0pt}arm{\isacharunderscore}{\kern0pt}axSep%
\isanewline%
}%
\SNIP{Hybrids-Paper-Statements:thm:cz-arm-axSep-1}{%
\isa{\isaconst{gfold{\isacharunderscore}{\kern0pt}snd}\ \isavar{Gk}\ \isaconst{kst{\isachardot}{\kern0pt}cz{\isacharunderscore}{\kern0pt}NT}\ \isavar{Dt}\ \isaconst{rga{\isachardot}{\kern0pt}cz{\isacharunderscore}{\kern0pt}axSepIdx}}%
}%
\SNIP{Hybrids-Paper-Statements:thm:cz-arm-eqRefl-0}{%
\isakeywordONE{thm}\isamarkupfalse%
\ cz{\isacharunderscore}{\kern0pt}arm{\isacharunderscore}{\kern0pt}eqRefl%
\isanewline%
}%
\SNIP{Hybrids-Paper-Statements:thm:cz-arm-eqRefl-1}{%
\isa{\isaconst{gfold{\isacharunderscore}{\kern0pt}snd}\ \isavar{Gk}\ \isaconst{kst{\isachardot}{\kern0pt}cz{\isacharunderscore}{\kern0pt}NT}\ \isavar{Dt}\ \isaconst{rga{\isachardot}{\kern0pt}cz{\isacharunderscore}{\kern0pt}eqReflIdx}}%
}%
\SNIP{Hybrids-Paper-Statements:thm:cz-arm-eqSubs-0}{%
\isakeywordONE{thm}\isamarkupfalse%
\ cz{\isacharunderscore}{\kern0pt}arm{\isacharunderscore}{\kern0pt}eqSubs%
\isanewline%
}%
\SNIP{Hybrids-Paper-Statements:thm:cz-arm-eqSubs-1}{%
\isa{\isaconst{gfold{\isacharunderscore}{\kern0pt}snd}\ \isavar{Gk}\ \isaconst{kst{\isachardot}{\kern0pt}cz{\isacharunderscore}{\kern0pt}NT}\ \isavar{Dt}\ \isaconst{rga{\isachardot}{\kern0pt}cz{\isacharunderscore}{\kern0pt}eqSubsIdx}}%
}%
\SNIP{Hybrids-Paper-Statements:thm:cz-arm-eqSym-0}{%
\isakeywordONE{thm}\isamarkupfalse%
\ cz{\isacharunderscore}{\kern0pt}arm{\isacharunderscore}{\kern0pt}eqSym%
\isanewline%
}%
\SNIP{Hybrids-Paper-Statements:thm:cz-arm-eqSym-1}{%
\isa{\isaconst{gfold{\isacharunderscore}{\kern0pt}snd}\ \isavar{Gk}\ \isaconst{kst{\isachardot}{\kern0pt}cz{\isacharunderscore}{\kern0pt}NT}\ \isavar{Dt}\ \isaconst{rga{\isachardot}{\kern0pt}cz{\isacharunderscore}{\kern0pt}eqSymIdx}}%
}%
\SNIP{Hybrids-Paper-Statements:thm:cz-arm-eqTrans-0}{%
\isakeywordONE{thm}\isamarkupfalse%
\ cz{\isacharunderscore}{\kern0pt}arm{\isacharunderscore}{\kern0pt}eqTrans%
\isanewline%
}%
\SNIP{Hybrids-Paper-Statements:thm:cz-arm-eqTrans-1}{%
\isa{\isaconst{gfold{\isacharunderscore}{\kern0pt}snd}\ \isavar{Gk}\ \isaconst{kst{\isachardot}{\kern0pt}cz{\isacharunderscore}{\kern0pt}NT}\ \isavar{Dt}\ \isaconst{rga{\isachardot}{\kern0pt}cz{\isacharunderscore}{\kern0pt}eqTransIdx}}%
}%
\SNIP{Hybrids-Paper-Statements:thm:cz-rootE-0}{%
\isakeywordONE{thm}\isamarkupfalse%
\ cz{\isacharunderscore}{\kern0pt}rootE%
\isanewline%
}%
\SNIP{Hybrids-Paper-Statements:thm:cz-rootE-1}{%
\isa{{\isasymlbrakk}\isaconst{wfcW}\ \isafree{W}\ \isavar{{\isasymTheta}}{\isacharsemicolon}{\kern0pt}\ \isaconst{wft}\ \isavar{j}{\isacharsemicolon}{\kern0pt}\ \isavar{{\isasymTheta}}\ {\isasymturnstile}\ \isavar{j}\ \isactrlbold N{\isacharsemicolon}{\kern0pt}\ \isavar{{\isasymTheta}}\ {\isasymturnstile}\ \isaconst{rga{\isachardot}{\kern0pt}cmp}\ \isaconst{rga{\isachardot}{\kern0pt}length{\isacharunderscore}{\kern0pt}encIdx}\ \isactrlbold {\isasymcdot}\ \isaconst{rga{\isachardot}{\kern0pt}cpFst}\ \isavar{j}\ \isactrlbold {\isasymcdot}\ \isaconst{rga{\isachardot}{\kern0pt}cpFst}\ \isavar{j}\ \isactrlbold {\isacharequal}{\kern0pt}\ \isactrlbold {\isadigit{0}}{\isacharsemicolon}{\kern0pt}\ \isavar{{\isasymTheta}}\ {\isasymturnstile}\ \isaconst{rga{\isachardot}{\kern0pt}cpSnd}\ \isavar{j}\ \isactrlbold {\isacharequal}{\kern0pt}\ \isaconst{rga{\isachardot}{\kern0pt}cz{\isacharunderscore}{\kern0pt}badE}{\isacharsemicolon}{\kern0pt}\ \isavar{{\isasymTheta}}\ {\isasymturnstile}\ \isaconst{kst{\isachardot}{\kern0pt}cz{\isacharunderscore}{\kern0pt}NT}\ \isactrlbold {\isasymcdot}\ \isavar{j}{\isasymrbrakk}\ {\isasymLongrightarrow}\ \isavar{{\isasymTheta}}\ {\isasymturnstile}\ \isactrlbold S\ \isactrlbold {\isadigit{0}}\ \isactrlbold {\isacharequal}{\kern0pt}\ \isactrlbold {\isadigit{0}}}%
}%
\SNIP{Hybrids-Paper-Statements:thm:cz-sep-Sat-0}{%
\isakeywordONE{thm}\isamarkupfalse%
\ cz{\isacharunderscore}{\kern0pt}sep{\isacharunderscore}{\kern0pt}Sat%
\isanewline%
}%
\SNIP{Hybrids-Paper-Statements:thm:cz-sep-Sat-1}{%
\isa{{\isasymlbrakk}\isaconst{wfcW}\ \isafree{W}\ \isavar{{\isasymGamma}}{\isacharsemicolon}{\kern0pt}\ \isavar{{\isasymGamma}}\ {\isasymturnstile}\ \isavar{h}\ \isactrlbold N{\isacharsemicolon}{\kern0pt}\ \isaconst{wft}\ \isavar{h}{\isacharsemicolon}{\kern0pt}\ \isavar{{\isasymGamma}}\ {\isasymturnstile}\ \isafree{sS}\ \isavar{e}{\isacharsemicolon}{\kern0pt}\ \isavar{{\isasymGamma}}\ {\isasymturnstile}\ \isavar{H{\isadigit{0}}{\isachardot}{\kern0pt}{\isadigit{0}}}\ \isactrlbold N{\isacharsemicolon}{\kern0pt}\ \isaconst{wft}\ \isavar{H{\isadigit{0}}{\isachardot}{\kern0pt}{\isadigit{0}}}{\isacharsemicolon}{\kern0pt}\ \isavar{{\isasymGamma}}\ {\isasymturnstile}\ \isavar{H{\isadigit{0}}{\isachardot}{\kern0pt}{\isadigit{0}}}\ \isactrlbold {\isacharequal}{\kern0pt}\ \isaconst{rga{\isachardot}{\kern0pt}zrn{\isacharunderscore}{\kern0pt}iRen}\ {\isacharparenleft}{\kern0pt}\isaconst{rga{\isachardot}{\kern0pt}zrn{\isacharunderscore}{\kern0pt}mk}\ {\isacharparenleft}{\kern0pt}\isactrlbold n{\isadigit{1}}{\isacharparenright}{\kern0pt}\ \isactrlbold {\isadigit{0}}\ {\isacharparenleft}{\kern0pt}\isactrlbold n{\isadigit{0}}{\isacharparenright}{\kern0pt}\ {\isacharparenleft}{\kern0pt}\isactrlbold n{\isadigit{3}}{\isacharparenright}{\kern0pt}{\isacharparenright}{\kern0pt}\ \isavar{h}{\isasymrbrakk}\ {\isasymLongrightarrow}\ \isavar{{\isasymGamma}}\ {\isasymturnstile}\ \isaconst{kst{\isachardot}{\kern0pt}zsx{\isacharunderscore}{\kern0pt}Sat}\ {\isacharparenleft}{\kern0pt}\isaconst{rga{\isachardot}{\kern0pt}cz{\isacharunderscore}{\kern0pt}tcode}\ \isaconst{cz{\isacharunderscore}{\kern0pt}sepT}\ {\isacharparenleft}{\kern0pt}{\isasymlambda}{\isacharunderscore}{\kern0pt}{\isachardot}{\kern0pt}\ \isavar{H{\isadigit{0}}{\isachardot}{\kern0pt}{\isadigit{0}}}{\isacharparenright}{\kern0pt}{\isacharparenright}{\kern0pt}\ \isavar{e}}%
}%
\SNIP{Hybrids-Paper-Statements:thm:cz-tbl17-arms-0}{%
\isakeywordONE{thm}\isamarkupfalse%
\ cz{\isacharunderscore}{\kern0pt}tbl{\isadigit{1}}{\isadigit{7}}{\isacharunderscore}{\kern0pt}arms%
\isanewline%
}%
\SNIP{Hybrids-Paper-Statements:thm:cz-tbl17-arms-1}{%
\isa{\isavar{E}\ {\isasymin}\ \isaconst{set}\ \isaconst{rga{\isachardot}{\kern0pt}cz{\isacharunderscore}{\kern0pt}tbl{\isadigit{1}}{\isadigit{7}}}\ {\isasymLongrightarrow}\ \isaconst{gfold{\isacharunderscore}{\kern0pt}snd}\ \isavar{Gk}\ \isaconst{kst{\isachardot}{\kern0pt}cz{\isacharunderscore}{\kern0pt}NT}\ \isavar{Dt}\ \isavar{E}}%
}%
\SNIP{Hybrids-Paper-Statements:thm:cz-tbl-ConE-0}{%
\isakeywordONE{thm}\isamarkupfalse%
\ cz{\isacharunderscore}{\kern0pt}tbl{\isacharunderscore}{\kern0pt}ConE%
\isanewline%
}%
\SNIP{Hybrids-Paper-Statements:thm:cz-tbl-ConE-1}{%
\isa{{\isacharparenleft}{\kern0pt}{\isasymAnd}\isabound{E}{\isachardot}{\kern0pt}\ \isabound{E}\ {\isasymin}\ \isaconst{set}\ \isavar{Es}\ {\isasymLongrightarrow}\ \isaconst{gfold{\isacharunderscore}{\kern0pt}snd}\ {\isasymemptyset}\ \isaconst{kst{\isachardot}{\kern0pt}cz{\isacharunderscore}{\kern0pt}NT}\ {\isacharparenleft}{\kern0pt}\isaconst{rga{\isachardot}{\kern0pt}drvChkIdxG}\ \isavar{Es}{\isacharparenright}{\kern0pt}\ \isabound{E}{\isacharparenright}{\kern0pt}\ {\isasymLongrightarrow}\ {\isasymemptyset}\ {\isasymturnstile}\ \isaconst{rga{\isachardot}{\kern0pt}ConOf}\ {\isacharparenleft}{\kern0pt}\isaconst{rga{\isachardot}{\kern0pt}iChkD}\ {\isacharparenleft}{\kern0pt}\isaconst{rga{\isachardot}{\kern0pt}drvChkIdxG}\ \isavar{Es}{\isacharparenright}{\kern0pt}{\isacharparenright}{\kern0pt}\ \isaconst{rga{\isachardot}{\kern0pt}cz{\isacharunderscore}{\kern0pt}badE}}%
}%
\SNIP{Hybrids-Paper-Statements:thm:satx-All-0-0}{%
\isakeywordONE{thm}\isamarkupfalse%
\ satx{\isacharunderscore}{\kern0pt}All{\isacharunderscore}{\kern0pt}{\isadigit{0}}%
\isanewline%
}%
\SNIP{Hybrids-Paper-Statements:thm:satx-All-0-1}{%
\isa{{\isacharbraceleft}{\kern0pt}{\isacharbar}{\kern0pt}{\isacharbar}{\kern0pt}{\isacharbraceright}{\kern0pt}\ {\isasymturnstile}\ \isaconst{kst{\isachardot}{\kern0pt}satx{\isacharunderscore}{\kern0pt}axAll}}%
}%
\SNIP{Hybrids-Paper-Statements:thm:satx-Eq-0-0}{%
\isakeywordONE{thm}\isamarkupfalse%
\ satx{\isacharunderscore}{\kern0pt}Eq{\isacharunderscore}{\kern0pt}{\isadigit{0}}%
\isanewline%
}%
\SNIP{Hybrids-Paper-Statements:thm:satx-Eq-0-1}{%
\isa{{\isacharbraceleft}{\kern0pt}{\isacharbar}{\kern0pt}{\isacharbar}{\kern0pt}{\isacharbraceright}{\kern0pt}\ {\isasymturnstile}\ \isaconst{satx{\isacharunderscore}{\kern0pt}axEq}}%
}%
\SNIP{Hybrids-Paper-Statements:thm:satx-In-0-0}{%
\isakeywordONE{thm}\isamarkupfalse%
\ satx{\isacharunderscore}{\kern0pt}In{\isacharunderscore}{\kern0pt}{\isadigit{0}}%
\isanewline%
}%
\SNIP{Hybrids-Paper-Statements:thm:satx-In-0-1}{%
\isa{{\isacharbraceleft}{\kern0pt}{\isacharbar}{\kern0pt}{\isacharbar}{\kern0pt}{\isacharbraceright}{\kern0pt}\ {\isasymturnstile}\ \isaconst{satx{\isacharunderscore}{\kern0pt}axIn}}%
}%
\SNIP{Hybrids-Paper-Statements:context:cz-zfa-inf-0}{%
\isakeywordONE{context}\isamarkupfalse%
\ cz{\isacharunderscore}{\kern0pt}zfa{\isacharunderscore}{\kern0pt}inf%
}%
\SNIP{Hybrids-Paper-Statements:thm:cz-arm-axInf-0}{%
\isakeywordONE{thm}\isamarkupfalse%
\ cz{\isacharunderscore}{\kern0pt}arm{\isacharunderscore}{\kern0pt}axInf%
\isanewline%
}%
\SNIP{Hybrids-Paper-Statements:thm:cz-arm-axInf-1}{%
\isa{\isaconst{gfold{\isacharunderscore}{\kern0pt}snd}\ \isavar{Gk}\ \isaconst{kst{\isachardot}{\kern0pt}cz{\isacharunderscore}{\kern0pt}NT}\ \isavar{Dt}\ {\isacharparenleft}{\kern0pt}\isaconst{rga{\isachardot}{\kern0pt}cz{\isacharunderscore}{\kern0pt}axIdx}\ {\isacharparenleft}{\kern0pt}\isaconst{zf{\isacharunderscore}{\kern0pt}syntax{\isachardot}{\kern0pt}zf{\isacharunderscore}{\kern0pt}inf}\ {\isasymlbrace}\isaconst{roNot}{\isasymrbrace}\ {\isasymlbrace}\isaconst{roOr}{\isasymrbrace}\ {\isasymlbrace}\isaconst{roEq}{\isasymrbrace}\ {\isadigit{1}}{\isadigit{0}}\ {\isadigit{1}}{\isadigit{1}}{\isacharparenright}{\kern0pt}{\isacharparenright}{\kern0pt}}%
}%
\SNIP{Hybrids-Paper-Statements:thm:cz-tblZFCS-ConE-0}{%
\isakeywordONE{thm}\isamarkupfalse%
\ cz{\isacharunderscore}{\kern0pt}tblZFCS{\isacharunderscore}{\kern0pt}ConE%
\isanewline%
}%
\SNIP{Hybrids-Paper-Statements:thm:cz-tblZFCS-ConE-1}{%
\isa{{\isasymemptyset}\ {\isasymturnstile}\ \isaconst{rga{\isachardot}{\kern0pt}ConOf}\ {\isacharparenleft}{\kern0pt}\isaconst{rga{\isachardot}{\kern0pt}iChkD}\ {\isacharparenleft}{\kern0pt}\isaconst{rga{\isachardot}{\kern0pt}drvChkIdxG}\ \isaconst{rga{\isachardot}{\kern0pt}cz{\isacharunderscore}{\kern0pt}tblZFCS}{\isacharparenright}{\kern0pt}{\isacharparenright}{\kern0pt}\ \isaconst{rga{\isachardot}{\kern0pt}cz{\isacharunderscore}{\kern0pt}badE}}%
}%
\SNIP{Hybrids-Paper-Statements:thm:cz-tblZFX-arms-0}{%
\isakeywordONE{thm}\isamarkupfalse%
\ cz{\isacharunderscore}{\kern0pt}tblZFX{\isacharunderscore}{\kern0pt}arms%
\isanewline%
}%
\SNIP{Hybrids-Paper-Statements:thm:cz-tblZFX-arms-1}{%
\isa{\isavar{E}\ {\isasymin}\ \isaconst{set}\ {\isacharparenleft}{\kern0pt}{\isacharparenleft}{\kern0pt}\isaconst{rga{\isachardot}{\kern0pt}cz{\isacharunderscore}{\kern0pt}tbl{\isadigit{1}}{\isadigit{7}}X}\ {\isacharat}{\kern0pt}\ \isaconst{rga{\isachardot}{\kern0pt}cz{\isacharunderscore}{\kern0pt}axBlkX}{\isacharparenright}{\kern0pt}\ {\isacharat}{\kern0pt}\ {\isacharbrackleft}{\kern0pt}\isaconst{rga{\isachardot}{\kern0pt}cz{\isacharunderscore}{\kern0pt}axIdx}\ {\isacharparenleft}{\kern0pt}\isaconst{zf{\isacharunderscore}{\kern0pt}syntax{\isachardot}{\kern0pt}zf{\isacharunderscore}{\kern0pt}ac}\ {\isasymlbrace}\isaconst{roNot}{\isasymrbrace}\ {\isasymlbrace}\isaconst{roOr}{\isasymrbrace}\ {\isasymlbrace}\isaconst{roEq}{\isasymrbrace}\ {\isadigit{1}}{\isadigit{0}}\ {\isadigit{1}}{\isadigit{1}}{\isacharparenright}{\kern0pt}{\isacharbrackright}{\kern0pt}{\isacharparenright}{\kern0pt}\ {\isasymLongrightarrow}\ \isaconst{gfold{\isacharunderscore}{\kern0pt}snd}\ \isavar{Gk}\ \isaconst{kst{\isachardot}{\kern0pt}cz{\isacharunderscore}{\kern0pt}NT}\ \isavar{Dt}\ \isavar{E}}%
}%
\SNIP{Hybrids-Paper-Statements:thm:gtgc-ConE-0}{%
\isakeywordONE{thm}\isamarkupfalse%
\ gtgc{\isacharunderscore}{\kern0pt}ConE%
\isanewline%
}%
\SNIP{Hybrids-Paper-Statements:thm:gtgc-ConE-1}{%
\isa{{\isacharparenleft}{\kern0pt}{\isasymAnd}\isabound{{\isasymphi}}{\isachardot}{\kern0pt}\ \isabound{{\isasymphi}}\ {\isasymin}\ \isaconst{set}\ \isavar{Ps}\ {\isasymLongrightarrow}\ \isaconst{zf{\isacharunderscore}{\kern0pt}syntax{\isachardot}{\kern0pt}zz{\isacharunderscore}{\kern0pt}zwf}\ {\isasymlbrace}\isaconst{roNot}{\isasymrbrace}\ {\isasymlbrace}\isaconst{roOr}{\isasymrbrace}\ {\isasymlbrace}\isaconst{roEq}{\isasymrbrace}\ {\isadigit{1}}{\isadigit{0}}\ {\isadigit{1}}{\isadigit{1}}\ \isabound{{\isasymphi}}\ {\isasymand}\ \isaconst{Syntax{\isacharunderscore}{\kern0pt}Term{\isachardot}{\kern0pt}closed}\ \isabound{{\isasymphi}}\ {\isasymand}\ {\isacharparenleft}{\kern0pt}{\isasymforall}\isabound{{\isasymDelta}}{\isachardot}{\kern0pt}\ \isaconst{wfcW}\ \isafree{W}\ \isabound{{\isasymDelta}}\ {\isasymlongrightarrow}\ \isabound{{\isasymDelta}}\ {\isasymturnstile}\ \isaconst{gz{\isacharunderscore}{\kern0pt}tr}\ \isabound{{\isasymphi}}{\isacharparenright}{\kern0pt}{\isacharparenright}{\kern0pt}\ {\isasymLongrightarrow}\ {\isasymemptyset}\ {\isasymturnstile}\ \isaconst{rga{\isachardot}{\kern0pt}ConOf}\ {\isacharparenleft}{\kern0pt}\isaconst{rga{\isachardot}{\kern0pt}iChkD}\ {\isacharparenleft}{\kern0pt}\isaconst{rga{\isachardot}{\kern0pt}drvChkIdxG}\ {\isacharparenleft}{\kern0pt}\isaconst{rga{\isachardot}{\kern0pt}gtgc{\isacharunderscore}{\kern0pt}tbl}\ \isavar{Ps}{\isacharparenright}{\kern0pt}{\isacharparenright}{\kern0pt}{\isacharparenright}{\kern0pt}\ \isaconst{rga{\isachardot}{\kern0pt}cz{\isacharunderscore}{\kern0pt}badE}}%
}%
\SNIP{Hybrids-Paper-Statements:context:gms-psig-0}{%
\isakeywordONE{context}\isamarkupfalse%
\ gms{\isacharunderscore}{\kern0pt}psig%
}%
\SNIP{Hybrids-Paper-Statements:thm:e-subO-0}{%
\isakeywordONE{thm}\isamarkupfalse%
\ e{\isacharunderscore}{\kern0pt}subO%
\isanewline%
}%
\SNIP{Hybrids-Paper-Statements:thm:e-subO-1}{%
\isa{\isafree{eO}\ {\isacharparenleft}{\kern0pt}\isafree{jsO}\ \isavar{{\isasymsigma}}\ \isavar{a}{\isacharparenright}{\kern0pt}\ {\isacharequal}{\kern0pt}\ \isafree{stO}\ {\isacharparenleft}{\kern0pt}{\isasymlambda}\isabound{i}{\isachardot}{\kern0pt}\ \isafree{eO}\ {\isacharparenleft}{\kern0pt}\isavar{{\isasymsigma}}\ \isabound{i}{\isacharparenright}{\kern0pt}{\isacharparenright}{\kern0pt}\ {\isacharparenleft}{\kern0pt}\isafree{eO}\ \isavar{a}{\isacharparenright}{\kern0pt}}%
}%
\SNIP{Hybrids-Paper-Statements:thm:e-subT-0}{%
\isakeywordONE{thm}\isamarkupfalse%
\ e{\isacharunderscore}{\kern0pt}subT%
\isanewline%
}%
\SNIP{Hybrids-Paper-Statements:thm:e-subT-1}{%
\isa{\isafree{eT}\ {\isacharparenleft}{\kern0pt}\isafree{jsT}\ \isavar{{\isasymsigma}}\ \isavar{A}{\isacharparenright}{\kern0pt}\ {\isacharequal}{\kern0pt}\ \isafree{stT}\ {\isacharparenleft}{\kern0pt}{\isasymlambda}\isabound{i}{\isachardot}{\kern0pt}\ \isafree{eO}\ {\isacharparenleft}{\kern0pt}\isavar{{\isasymsigma}}\ \isabound{i}{\isacharparenright}{\kern0pt}{\isacharparenright}{\kern0pt}\ {\isacharparenleft}{\kern0pt}\isafree{eT}\ \isavar{A}{\isacharparenright}{\kern0pt}}%
}%
\SNIP{Hybrids-Paper-Statements:thm:e-var-0}{%
\isakeywordONE{thm}\isamarkupfalse%
\ e{\isacharunderscore}{\kern0pt}var%
\isanewline%
}%
\SNIP{Hybrids-Paper-Statements:thm:e-var-1}{%
\isa{\isafree{eO}\ {\isacharparenleft}{\kern0pt}\isafree{jV}\ \isavar{i}{\isacharparenright}{\kern0pt}\ {\isacharequal}{\kern0pt}\ \isafree{sVr}\ \isavar{i}}%
}%
\SNIP{Hybrids-Paper-Statements:thm:gms-MEq-id-0}{%
\isakeywordONE{thm}\isamarkupfalse%
\ gms{\isacharunderscore}{\kern0pt}MEq{\isacharunderscore}{\kern0pt}id%
\isanewline%
}%
\SNIP{Hybrids-Paper-Statements:thm:gms-MEq-id-1}{%
\isa{\isaconst{gms{\isacharunderscore}{\kern0pt}iCtx}\ \isavar{{\isasymGamma}}\ {\isasymLongrightarrow}\ \isaconst{gms{\isacharunderscore}{\kern0pt}MEq}\ {\isacharparenleft}{\kern0pt}\isaconst{gms{\isacharunderscore}{\kern0pt}eC}\ \isavar{{\isasymGamma}}{\isacharparenright}{\kern0pt}\ \isafree{sVr}\ \isafree{sVr}\ \isavar{{\isasymGamma}}}%
}%
\SNIP{Hybrids-Paper-Statements:thm:gms-MEq-refl1-0}{%
\isakeywordONE{thm}\isamarkupfalse%
\ gms{\isacharunderscore}{\kern0pt}MEq{\isacharunderscore}{\kern0pt}refl{\isadigit{1}}%
\isanewline%
}%
\SNIP{Hybrids-Paper-Statements:thm:gms-MEq-refl1-1}{%
\isa{\isaconst{gms{\isacharunderscore}{\kern0pt}MEq}\ \isavar{{\isasymDelta}}\ \isavar{{\isasymtau}}\ \isavar{{\isasymtau}{\isacharprime}{\kern0pt}}\ \isavar{{\isasymGamma}}\ {\isasymLongrightarrow}\ \isaconst{gms{\isacharunderscore}{\kern0pt}MEq}\ \isavar{{\isasymDelta}}\ \isavar{{\isasymtau}}\ \isavar{{\isasymtau}}\ \isavar{{\isasymGamma}}}%
}%
\SNIP{Hybrids-Paper-Statements:thm:gms-MEq-refl2-0}{%
\isakeywordONE{thm}\isamarkupfalse%
\ gms{\isacharunderscore}{\kern0pt}MEq{\isacharunderscore}{\kern0pt}refl{\isadigit{2}}%
\isanewline%
}%
\SNIP{Hybrids-Paper-Statements:thm:gms-MEq-refl2-1}{%
\isa{\isaconst{gms{\isacharunderscore}{\kern0pt}MEq}\ \isavar{{\isasymDelta}}\ \isavar{{\isasymtau}}\ \isavar{{\isasymtau}{\isacharprime}{\kern0pt}}\ \isavar{{\isasymGamma}}\ {\isasymLongrightarrow}\ \isaconst{gms{\isacharunderscore}{\kern0pt}MEq}\ \isavar{{\isasymDelta}}\ \isavar{{\isasymtau}{\isacharprime}{\kern0pt}}\ \isavar{{\isasymtau}{\isacharprime}{\kern0pt}}\ \isavar{{\isasymGamma}}}%
}%
\SNIP{Hybrids-Paper-Statements:thm:gms-MEq-sym-0}{%
\isakeywordONE{thm}\isamarkupfalse%
\ gms{\isacharunderscore}{\kern0pt}MEq{\isacharunderscore}{\kern0pt}sym%
\isanewline%
}%
\SNIP{Hybrids-Paper-Statements:thm:gms-MEq-sym-1}{%
\isa{\isaconst{gms{\isacharunderscore}{\kern0pt}MEq}\ \isavar{{\isasymDelta}}\ \isavar{{\isasymtau}}\ \isavar{{\isasymtau}{\isacharprime}{\kern0pt}}\ \isavar{{\isasymGamma}}\ {\isasymLongrightarrow}\ \isaconst{gms{\isacharunderscore}{\kern0pt}MEq}\ \isavar{{\isasymDelta}}\ \isavar{{\isasymtau}{\isacharprime}{\kern0pt}}\ \isavar{{\isasymtau}}\ \isavar{{\isasymGamma}}}%
}%
\SNIP{Hybrids-Paper-Statements:thm:gms-MEq-up-0}{%
\isakeywordONE{thm}\isamarkupfalse%
\ gms{\isacharunderscore}{\kern0pt}MEq{\isacharunderscore}{\kern0pt}up%
\isanewline%
}%
\SNIP{Hybrids-Paper-Statements:thm:gms-MEq-up-1}{%
\isa{{\isasymlbrakk}\isaconst{gms{\isacharunderscore}{\kern0pt}MEq}\ \isavar{{\isasymTheta}}\ \isavar{{\isasymrho}}\ \isavar{{\isasymrho}{\isacharprime}{\kern0pt}}\ \isavar{{\isasymGamma}}{\isacharsemicolon}{\kern0pt}\ \isaconst{gms{\isacharunderscore}{\kern0pt}iTy}\ \isavar{{\isasymGamma}}\ \isavar{A}{\isasymrbrakk}\ {\isasymLongrightarrow}\ \isaconst{gms{\isacharunderscore}{\kern0pt}MEq}\ {\isacharparenleft}{\kern0pt}\isafree{sExt}\ {\isacharparenleft}{\kern0pt}\isaconst{gms{\isacharunderscore}{\kern0pt}dT}\ \isavar{{\isasymrho}}\ \isavar{A}{\isacharparenright}{\kern0pt}\ \isavar{{\isasymTheta}}{\isacharparenright}{\kern0pt}\ {\isacharparenleft}{\kern0pt}\isaconst{gms{\isacharunderscore}{\kern0pt}sup}\ \isavar{{\isasymrho}}{\isacharparenright}{\kern0pt}\ {\isacharparenleft}{\kern0pt}\isaconst{gms{\isacharunderscore}{\kern0pt}sup}\ \isavar{{\isasymrho}{\isacharprime}{\kern0pt}}{\isacharparenright}{\kern0pt}\ {\isacharparenleft}{\kern0pt}\isavar{A}\ {\isacharhash}{\kern0pt}\ \isavar{{\isasymGamma}}{\isacharparenright}{\kern0pt}}%
}%
\SNIP{Hybrids-Paper-Statements:thm:gms-MS-nth-0}{%
\isakeywordONE{thm}\isamarkupfalse%
\ gms{\isacharunderscore}{\kern0pt}MS{\isacharunderscore}{\kern0pt}nth%
\isanewline%
}%
\SNIP{Hybrids-Paper-Statements:thm:gms-MS-nth-1}{%
\isa{{\isasymlbrakk}\isaconst{gms{\isacharunderscore}{\kern0pt}MS}\ \isavar{{\isasymDelta}}\ \isavar{{\isasymtau}}\ \isavar{{\isasymtau}{\isacharprime}{\kern0pt}}\ \isavar{{\isasymGamma}}{\isacharsemicolon}{\kern0pt}\ \isavar{i}\ {\isacharless}{\kern0pt}\ \isaconst{length}\ \isavar{{\isasymGamma}}{\isasymrbrakk}\ {\isasymLongrightarrow}\ \isafree{sE}\ \isavar{{\isasymDelta}}\ {\isacharparenleft}{\kern0pt}\isavar{{\isasymtau}}\ \isavar{i}{\isacharparenright}{\kern0pt}\ {\isacharparenleft}{\kern0pt}\isaconst{gms{\isacharunderscore}{\kern0pt}dT}\ {\isacharparenleft}{\kern0pt}{\isasymlambda}\isabound{j}{\isachardot}{\kern0pt}\ \isavar{{\isasymtau}}\ {\isacharparenleft}{\kern0pt}\isaconst{Suc}\ \isavar{i}\ {\isacharplus}{\kern0pt}\ \isabound{j}{\isacharparenright}{\kern0pt}{\isacharparenright}{\kern0pt}\ {\isacharparenleft}{\kern0pt}\isavar{{\isasymGamma}}\ {\isacharbang}{\kern0pt}\ \isavar{i}{\isacharparenright}{\kern0pt}{\isacharparenright}{\kern0pt}}%
}%
\SNIP{Hybrids-Paper-Statements:thm:gms-dT-inst-0}{%
\isakeywordONE{thm}\isamarkupfalse%
\ gms{\isacharunderscore}{\kern0pt}dT{\isacharunderscore}{\kern0pt}inst%
\isanewline%
}%
\SNIP{Hybrids-Paper-Statements:thm:gms-dT-inst-1}{%
\isa{\isaconst{gms{\isacharunderscore}{\kern0pt}dT}\ \isavar{{\isasymtau}}\ {\isacharparenleft}{\kern0pt}\isafree{jiT}\ \isavar{a}\ \isavar{B}{\isacharparenright}{\kern0pt}\ {\isacharequal}{\kern0pt}\ \isaconst{gms{\isacharunderscore}{\kern0pt}dT}\ {\isacharparenleft}{\kern0pt}\isaconst{case{\isacharunderscore}{\kern0pt}nat}\ {\isacharparenleft}{\kern0pt}\isaconst{gms{\isacharunderscore}{\kern0pt}dO}\ \isavar{{\isasymtau}}\ \isavar{a}{\isacharparenright}{\kern0pt}\ \isavar{{\isasymtau}}{\isacharparenright}{\kern0pt}\ \isavar{B}}%
}%
\SNIP{Hybrids-Paper-Statements:thm:gms-i-eqMorEl-0}{%
\isakeywordONE{thm}\isamarkupfalse%
\ gms{\isacharunderscore}{\kern0pt}i{\isacharunderscore}{\kern0pt}eqMorEl%
\isanewline%
}%
\SNIP{Hybrids-Paper-Statements:thm:gms-i-eqMorEl-1}{%
\isa{{\isasymlbrakk}\isaconst{gms{\isacharunderscore}{\kern0pt}iEl}\ \isavar{{\isasymGamma}}\ \isavar{b}\ \isavar{B}{\isacharsemicolon}{\kern0pt}\ \isavar{k}\ {\isasymle}\ \isaconst{length}\ \isavar{{\isasymGamma}}{\isacharsemicolon}{\kern0pt}\ \isaconst{gms{\isacharunderscore}{\kern0pt}iMor}\ \isavar{{\isasymDelta}}\ {\isacharparenleft}{\kern0pt}{\isasymlambda}\isabound{i}{\isachardot}{\kern0pt}\ \isavar{{\isasymsigma}}\ {\isacharparenleft}{\kern0pt}\isavar{k}\ {\isacharplus}{\kern0pt}\ \isabound{i}{\isacharparenright}{\kern0pt}{\isacharparenright}{\kern0pt}\ {\isacharparenleft}{\kern0pt}\isaconst{drop}\ \isavar{k}\ \isavar{{\isasymGamma}}{\isacharparenright}{\kern0pt}{\isacharsemicolon}{\kern0pt}\ {\isasymAnd}\isabound{i}{\isachardot}{\kern0pt}\ \isaconst{Suc}\ \isabound{i}\ {\isacharless}{\kern0pt}\ \isavar{k}\ {\isasymLongrightarrow}\ \isaconst{gms{\isacharunderscore}{\kern0pt}iTy}\ {\isacharparenleft}{\kern0pt}\isaconst{drop}\ {\isacharparenleft}{\kern0pt}\isaconst{Suc}\ \isabound{i}{\isacharparenright}{\kern0pt}\ \isavar{{\isasymGamma}}{\isacharparenright}{\kern0pt}\ {\isacharparenleft}{\kern0pt}\isavar{{\isasymGamma}}\ {\isacharbang}{\kern0pt}\ \isabound{i}{\isacharparenright}{\kern0pt}{\isacharsemicolon}{\kern0pt}\ {\isasymAnd}\isabound{i}{\isachardot}{\kern0pt}\ \isabound{i}\ {\isacharless}{\kern0pt}\ \isavar{k}\ {\isasymLongrightarrow}\ \isaconst{gms{\isacharunderscore}{\kern0pt}iElEq}\ \isavar{{\isasymDelta}}\ {\isacharparenleft}{\kern0pt}\isavar{{\isasymsigma}}\ \isabound{i}{\isacharparenright}{\kern0pt}\ {\isacharparenleft}{\kern0pt}\isavar{{\isasymsigma}{\isacharprime}{\kern0pt}}\ \isabound{i}{\isacharparenright}{\kern0pt}\ {\isacharparenleft}{\kern0pt}\isafree{jsT}\ {\isacharparenleft}{\kern0pt}{\isasymlambda}\isabound{j}{\isachardot}{\kern0pt}\ \isavar{{\isasymsigma}}\ {\isacharparenleft}{\kern0pt}\isaconst{Suc}\ {\isacharparenleft}{\kern0pt}\isabound{i}\ {\isacharplus}{\kern0pt}\ \isabound{j}{\isacharparenright}{\kern0pt}{\isacharparenright}{\kern0pt}{\isacharparenright}{\kern0pt}\ {\isacharparenleft}{\kern0pt}\isavar{{\isasymGamma}}\ {\isacharbang}{\kern0pt}\ \isabound{i}{\isacharparenright}{\kern0pt}{\isacharparenright}{\kern0pt}{\isacharsemicolon}{\kern0pt}\ {\isasymAnd}\isabound{i}{\isachardot}{\kern0pt}\ \isavar{k}\ {\isasymle}\ \isabound{i}\ {\isasymLongrightarrow}\ \isavar{{\isasymsigma}{\isacharprime}{\kern0pt}}\ \isabound{i}\ {\isacharequal}{\kern0pt}\ \isavar{{\isasymsigma}}\ \isabound{i}{\isasymrbrakk}\ {\isasymLongrightarrow}\ \isaconst{gms{\isacharunderscore}{\kern0pt}iElEq}\ \isavar{{\isasymDelta}}\ {\isacharparenleft}{\kern0pt}\isafree{jsO}\ \isavar{{\isasymsigma}}\ \isavar{b}{\isacharparenright}{\kern0pt}\ {\isacharparenleft}{\kern0pt}\isafree{jsO}\ \isavar{{\isasymsigma}{\isacharprime}{\kern0pt}}\ \isavar{b}{\isacharparenright}{\kern0pt}\ {\isacharparenleft}{\kern0pt}\isafree{jsT}\ \isavar{{\isasymsigma}}\ \isavar{B}{\isacharparenright}{\kern0pt}}%
}%
\SNIP{Hybrids-Paper-Statements:thm:gms-i-hyp-0}{%
\isakeywordONE{thm}\isamarkupfalse%
\ gms{\isacharunderscore}{\kern0pt}i{\isacharunderscore}{\kern0pt}hyp%
\isanewline%
}%
\SNIP{Hybrids-Paper-Statements:thm:gms-i-hyp-1}{%
\isa{\isaconst{gms{\isacharunderscore}{\kern0pt}iTy}\ \isavar{{\isasymGamma}}\ \isavar{A}\ {\isasymLongrightarrow}\ \isaconst{gms{\isacharunderscore}{\kern0pt}iEl}\ {\isacharparenleft}{\kern0pt}\isavar{A}\ {\isacharhash}{\kern0pt}\ \isavar{{\isasymGamma}}{\isacharparenright}{\kern0pt}\ {\isacharparenleft}{\kern0pt}\isafree{jV}\ {\isadigit{0}}{\isacharparenright}{\kern0pt}\ {\isacharparenleft}{\kern0pt}\isafree{jlT}\ \isavar{A}{\isacharparenright}{\kern0pt}}%
}%
\SNIP{Hybrids-Paper-Statements:thm:gms-i-instTy-0}{%
\isakeywordONE{thm}\isamarkupfalse%
\ gms{\isacharunderscore}{\kern0pt}i{\isacharunderscore}{\kern0pt}instTy%
\isanewline%
}%
\SNIP{Hybrids-Paper-Statements:thm:gms-i-instTy-1}{%
\isa{{\isasymlbrakk}\isaconst{gms{\isacharunderscore}{\kern0pt}iEl}\ \isavar{{\isasymGamma}}\ \isavar{a}\ \isavar{A}{\isacharsemicolon}{\kern0pt}\ \isaconst{gms{\isacharunderscore}{\kern0pt}iTy}\ {\isacharparenleft}{\kern0pt}\isavar{A}\ {\isacharhash}{\kern0pt}\ \isavar{{\isasymGamma}}{\isacharparenright}{\kern0pt}\ \isavar{B}{\isasymrbrakk}\ {\isasymLongrightarrow}\ \isaconst{gms{\isacharunderscore}{\kern0pt}iTy}\ \isavar{{\isasymGamma}}\ {\isacharparenleft}{\kern0pt}\isafree{jiT}\ \isavar{a}\ \isavar{B}{\isacharparenright}{\kern0pt}}%
}%
\SNIP{Hybrids-Paper-Statements:thm:gms-read-El-0}{%
\isakeywordONE{thm}\isamarkupfalse%
\ gms{\isacharunderscore}{\kern0pt}read{\isacharunderscore}{\kern0pt}El%
\isanewline%
}%
\SNIP{Hybrids-Paper-Statements:thm:gms-read-El-1}{%
\isa{{\isasymlbrakk}\isaconst{gms{\isacharunderscore}{\kern0pt}iCtx}\ \isavar{{\isasymGamma}}{\isacharsemicolon}{\kern0pt}\ \isaconst{gms{\isacharunderscore}{\kern0pt}iEl}\ \isavar{{\isasymGamma}}\ \isavar{a}\ \isavar{A}{\isasymrbrakk}\ {\isasymLongrightarrow}\ \isafree{sE}\ {\isacharparenleft}{\kern0pt}\isaconst{gms{\isacharunderscore}{\kern0pt}eC}\ \isavar{{\isasymGamma}}{\isacharparenright}{\kern0pt}\ {\isacharparenleft}{\kern0pt}\isafree{eO}\ \isavar{a}{\isacharparenright}{\kern0pt}\ {\isacharparenleft}{\kern0pt}\isafree{eT}\ \isavar{A}{\isacharparenright}{\kern0pt}}%
}%
\SNIP{Hybrids-Paper-Statements:thm:gms-read-ElEq-0}{%
\isakeywordONE{thm}\isamarkupfalse%
\ gms{\isacharunderscore}{\kern0pt}read{\isacharunderscore}{\kern0pt}ElEq%
\isanewline%
}%
\SNIP{Hybrids-Paper-Statements:thm:gms-read-ElEq-1}{%
\isa{{\isasymlbrakk}\isaconst{gms{\isacharunderscore}{\kern0pt}iCtx}\ \isavar{{\isasymGamma}}{\isacharsemicolon}{\kern0pt}\ \isaconst{gms{\isacharunderscore}{\kern0pt}iElEq}\ \isavar{{\isasymGamma}}\ \isavar{a}\ \isavar{b}\ \isavar{A}{\isasymrbrakk}\ {\isasymLongrightarrow}\ \isafree{sEE}\ {\isacharparenleft}{\kern0pt}\isaconst{gms{\isacharunderscore}{\kern0pt}eC}\ \isavar{{\isasymGamma}}{\isacharparenright}{\kern0pt}\ {\isacharparenleft}{\kern0pt}\isafree{eO}\ \isavar{a}{\isacharparenright}{\kern0pt}\ {\isacharparenleft}{\kern0pt}\isafree{eO}\ \isavar{b}{\isacharparenright}{\kern0pt}\ {\isacharparenleft}{\kern0pt}\isafree{eT}\ \isavar{A}{\isacharparenright}{\kern0pt}}%
}%
\SNIP{Hybrids-Paper-Statements:thm:gms-read-Mor-0}{%
\isakeywordONE{thm}\isamarkupfalse%
\ gms{\isacharunderscore}{\kern0pt}read{\isacharunderscore}{\kern0pt}Mor%
\isanewline%
}%
\SNIP{Hybrids-Paper-Statements:thm:gms-read-Mor-1}{%
\isa{{\isasymlbrakk}\isaconst{gms{\isacharunderscore}{\kern0pt}iCtx}\ \isavar{{\isasymDelta}}{\isacharsemicolon}{\kern0pt}\ \isaconst{gms{\isacharunderscore}{\kern0pt}iMor}\ \isavar{{\isasymDelta}}\ \isavar{{\isasymsigma}}\ \isavar{{\isasymGamma}}{\isasymrbrakk}\ {\isasymLongrightarrow}\ \isaconst{gms{\isacharunderscore}{\kern0pt}MEq}\ {\isacharparenleft}{\kern0pt}\isaconst{gms{\isacharunderscore}{\kern0pt}eC}\ \isavar{{\isasymDelta}}{\isacharparenright}{\kern0pt}\ {\isacharparenleft}{\kern0pt}{\isasymlambda}\isabound{i}{\isachardot}{\kern0pt}\ \isafree{eO}\ {\isacharparenleft}{\kern0pt}\isavar{{\isasymsigma}}\ \isabound{i}{\isacharparenright}{\kern0pt}{\isacharparenright}{\kern0pt}\ {\isacharparenleft}{\kern0pt}{\isasymlambda}\isabound{i}{\isachardot}{\kern0pt}\ \isafree{eO}\ {\isacharparenleft}{\kern0pt}\isavar{{\isasymsigma}}\ \isabound{i}{\isacharparenright}{\kern0pt}{\isacharparenright}{\kern0pt}\ \isavar{{\isasymGamma}}}%
}%
\SNIP{Hybrids-Paper-Statements:thm:gms-read-Ok-0}{%
\isakeywordONE{thm}\isamarkupfalse%
\ gms{\isacharunderscore}{\kern0pt}read{\isacharunderscore}{\kern0pt}Ok%
\isanewline%
}%
\SNIP{Hybrids-Paper-Statements:thm:gms-read-Ok-1}{%
\isa{\isaconst{gms{\isacharunderscore}{\kern0pt}iCtx}\ \isavar{{\isasymGamma}}\ {\isasymLongrightarrow}\ \isafree{sC}\ {\isacharparenleft}{\kern0pt}\isaconst{gms{\isacharunderscore}{\kern0pt}eC}\ \isavar{{\isasymGamma}}{\isacharparenright}{\kern0pt}}%
}%
\SNIP{Hybrids-Paper-Statements:thm:gms-read-Ty-0}{%
\isakeywordONE{thm}\isamarkupfalse%
\ gms{\isacharunderscore}{\kern0pt}read{\isacharunderscore}{\kern0pt}Ty%
\isanewline%
}%
\SNIP{Hybrids-Paper-Statements:thm:gms-read-Ty-1}{%
\isa{{\isasymlbrakk}\isaconst{gms{\isacharunderscore}{\kern0pt}iCtx}\ \isavar{{\isasymGamma}}{\isacharsemicolon}{\kern0pt}\ \isaconst{gms{\isacharunderscore}{\kern0pt}iTy}\ \isavar{{\isasymGamma}}\ \isavar{A}{\isasymrbrakk}\ {\isasymLongrightarrow}\ \isafree{sT}\ {\isacharparenleft}{\kern0pt}\isaconst{gms{\isacharunderscore}{\kern0pt}eC}\ \isavar{{\isasymGamma}}{\isacharparenright}{\kern0pt}\ {\isacharparenleft}{\kern0pt}\isafree{eT}\ \isavar{A}{\isacharparenright}{\kern0pt}}%
}%
\SNIP{Hybrids-Paper-Statements:context:fo-dom-0}{%
\isakeywordONE{context}\isamarkupfalse%
\ fo{\isacharunderscore}{\kern0pt}dom%
}%
\SNIP{Hybrids-Paper-Statements:thm:fd-allE-beta-0}{%
\isakeywordONE{thm}\isamarkupfalse%
\ fd{\isacharunderscore}{\kern0pt}allE{\isacharunderscore}{\kern0pt}beta%
\isanewline%
}%
\SNIP{Hybrids-Paper-Statements:thm:fd-allE-beta-1}{%
\isa{{\isasymlbrakk}\isavar{{\isasymGamma}}\ {\isasymturnstile}\ \isafree{Qf}\ {\isacharparenleft}{\kern0pt}\isactrlbold {\isasymlambda}\isavar{b}{\isacharparenright}{\kern0pt}{\isacharsemicolon}{\kern0pt}\ \isavar{{\isasymGamma}}\ {\isasymturnstile}\ \isafree{Dm}\ \isavar{x}{\isasymrbrakk}\ {\isasymLongrightarrow}\ \isavar{{\isasymGamma}}\ {\isasymturnstile}\ \isaconst{bsub}\ \isavar{x}\ \isavar{b}}%
}%
\SNIP{Hybrids-Paper-Statements:thm:fd-and-TB-0}{%
\isakeywordONE{thm}\isamarkupfalse%
\ fd{\isacharunderscore}{\kern0pt}and{\isacharunderscore}{\kern0pt}TB%
\isanewline%
}%
\SNIP{Hybrids-Paper-Statements:thm:fd-and-TB-1}{%
\isa{{\isasymlbrakk}\isavar{{\isasymGamma}}\ {\isasymturnstile}\ \isavar{p}\ \isactrlbold B{\isacharsemicolon}{\kern0pt}\ \isavar{p}\ {\isasymtriangleright}\ \isavar{{\isasymGamma}}\ {\isasymturnstile}\ \isavar{q}\ \isactrlbold B{\isasymrbrakk}\ {\isasymLongrightarrow}\ \isavar{{\isasymGamma}}\ {\isasymturnstile}\ \isavar{p}\ \isactrlbold {\isasymand}\ \isavar{q}\ \isactrlbold B}%
}%
\SNIP{Hybrids-Paper-Statements:thm:fd-eq-trans-0}{%
\isakeywordONE{thm}\isamarkupfalse%
\ fd{\isacharunderscore}{\kern0pt}eq{\isacharunderscore}{\kern0pt}trans%
\isanewline%
}%
\SNIP{Hybrids-Paper-Statements:thm:fd-eq-trans-1}{%
\isa{{\isasymlbrakk}\isavar{{\isasymGamma}}\ {\isasymturnstile}\ \isafree{Eq}\ \isavar{a}\ \isavar{b}{\isacharsemicolon}{\kern0pt}\ \isavar{{\isasymGamma}}\ {\isasymturnstile}\ \isafree{Eq}\ \isavar{b}\ \isavar{c}{\isasymrbrakk}\ {\isasymLongrightarrow}\ \isavar{{\isasymGamma}}\ {\isasymturnstile}\ \isafree{Eq}\ \isavar{a}\ \isavar{c}}%
}%
\SNIP{Hybrids-Paper-Statements:thm:fd-not-allI-beta-0}{%
\isakeywordONE{thm}\isamarkupfalse%
\ fd{\isacharunderscore}{\kern0pt}not{\isacharunderscore}{\kern0pt}allI{\isacharunderscore}{\kern0pt}beta%
\isanewline%
}%
\SNIP{Hybrids-Paper-Statements:thm:fd-not-allI-beta-1}{%
\isa{{\isasymlbrakk}\isavar{{\isasymGamma}}\ {\isasymturnstile}\ \isactrlbold {\isasymnot}\isaconst{bsub}\ \isavar{x}\ \isavar{b}{\isacharsemicolon}{\kern0pt}\ \isavar{{\isasymGamma}}\ {\isasymturnstile}\ \isafree{Dm}\ \isavar{x}{\isasymrbrakk}\ {\isasymLongrightarrow}\ \isavar{{\isasymGamma}}\ {\isasymturnstile}\ \isactrlbold {\isasymnot}\isafree{Qf}\ {\isacharparenleft}{\kern0pt}\isactrlbold {\isasymlambda}\isavar{b}{\isacharparenright}{\kern0pt}}%
}%
\SNIP{Hybrids-Paper-Statements:thm:fd-wpI-all-0}{%
\isakeywordONE{thm}\isamarkupfalse%
\ fd{\isacharunderscore}{\kern0pt}wpI{\isacharunderscore}{\kern0pt}all%
\isanewline%
}%
\SNIP{Hybrids-Paper-Statements:thm:fd-wpI-all-1}{%
\isa{{\isasymlbrakk}\isaconst{wfcW}\ \isafree{W}\ \isavar{{\isasymGamma}}{\isacharsemicolon}{\kern0pt}\ {\isasymAnd}\isabound{{\isasymDelta}}\ \isabound{x}{\isachardot}{\kern0pt}\ {\isasymlbrakk}\isaconst{wfcW}\ \isafree{W}\ \isabound{{\isasymDelta}}{\isacharsemicolon}{\kern0pt}\ {\isasymAnd}\isabound{{\isasymphi}}{\isachardot}{\kern0pt}\ \isavar{{\isasymGamma}}\ {\isasymturnstile}\ \isabound{{\isasymphi}}\ {\isasymLongrightarrow}\ \isabound{{\isasymDelta}}\ {\isasymturnstile}\ \isabound{{\isasymphi}}{\isacharsemicolon}{\kern0pt}\ \isabound{{\isasymDelta}}\ {\isasymturnstile}\ \isafree{Dm}\ \isabound{x}{\isasymrbrakk}\ {\isasymLongrightarrow}\ \isabound{{\isasymDelta}}\ {\isasymturnstile}\ \isaconst{bsub}\ \isabound{x}\ \isavar{b}{\isasymrbrakk}\ {\isasymLongrightarrow}\ \isavar{{\isasymGamma}}\ {\isasymturnstile}\ \isafree{Qf}\ {\isacharparenleft}{\kern0pt}\isactrlbold {\isasymlambda}\isavar{b}{\isacharparenright}{\kern0pt}}%
}%
\SNIP{Hybrids-Paper-Statements:thm:fd-wp-not-allE-0}{%
\isakeywordONE{thm}\isamarkupfalse%
\ fd{\isacharunderscore}{\kern0pt}wp{\isacharunderscore}{\kern0pt}not{\isacharunderscore}{\kern0pt}allE%
\isanewline%
}%
\SNIP{Hybrids-Paper-Statements:thm:fd-wp-not-allE-1}{%
\isa{{\isasymlbrakk}\isavar{{\isasymGamma}}\ {\isasymturnstile}\ \isactrlbold {\isasymnot}\isafree{Qf}\ {\isacharparenleft}{\kern0pt}\isactrlbold {\isasymlambda}\isavar{b}{\isacharparenright}{\kern0pt}{\isacharsemicolon}{\kern0pt}\ \isaconst{wfcW}\ \isafree{W}\ \isavar{{\isasymGamma}}{\isacharsemicolon}{\kern0pt}\ {\isasymAnd}\isabound{{\isasymDelta}}\ \isabound{x}{\isachardot}{\kern0pt}\ {\isasymlbrakk}\isaconst{wfcW}\ \isafree{W}\ \isabound{{\isasymDelta}}{\isacharsemicolon}{\kern0pt}\ {\isasymAnd}\isabound{{\isasymphi}}{\isachardot}{\kern0pt}\ \isavar{{\isasymGamma}}\ {\isasymturnstile}\ \isabound{{\isasymphi}}\ {\isasymLongrightarrow}\ \isabound{{\isasymDelta}}\ {\isasymturnstile}\ \isabound{{\isasymphi}}{\isacharsemicolon}{\kern0pt}\ \isabound{{\isasymDelta}}\ {\isasymturnstile}\ \isafree{Dm}\ \isabound{x}{\isacharsemicolon}{\kern0pt}\ \isabound{{\isasymDelta}}\ {\isasymturnstile}\ \isactrlbold {\isasymnot}\isaconst{bsub}\ \isabound{x}\ \isavar{b}{\isasymrbrakk}\ {\isasymLongrightarrow}\ \isabound{{\isasymDelta}}\ {\isasymturnstile}\ \isavar{c}{\isasymrbrakk}\ {\isasymLongrightarrow}\ \isavar{{\isasymGamma}}\ {\isasymturnstile}\ \isavar{c}}%
}%
\SNIP{Hybrids-Paper-Statements:thm:zsx-sel2-1-0}{%
\isakeywordONE{thm}\isamarkupfalse%
\ zsx{\isacharunderscore}{\kern0pt}sel{\isadigit{2}}{\isacharunderscore}{\kern0pt}{\isadigit{1}}%
\isanewline%
}%
\SNIP{Hybrids-Paper-Statements:thm:zsx-sel2-1-1}{%
\isa{{\isasymlbrakk}\isavar{{\isasymGamma}}\ {\isasymturnstile}\ \isavar{g{\isadigit{1}}{\isachardot}{\kern0pt}{\isadigit{0}}}{\isacharsemicolon}{\kern0pt}\ \isavar{{\isasymGamma}}\ {\isasymturnstile}\ \isactrlbold {\isasymnot}\isavar{g{\isadigit{2}}{\isachardot}{\kern0pt}{\isadigit{0}}}{\isacharsemicolon}{\kern0pt}\ \isafree{W}\ \isavar{g{\isadigit{1}}{\isachardot}{\kern0pt}{\isadigit{0}}}{\isacharsemicolon}{\kern0pt}\ \isafree{W}\ \isavar{g{\isadigit{2}}{\isachardot}{\kern0pt}{\isadigit{0}}}{\isacharsemicolon}{\kern0pt}\ \isafree{W}\ \isavar{M}{\isacharsemicolon}{\kern0pt}\ \isafree{W}\ \isavar{E}{\isasymrbrakk}\ {\isasymLongrightarrow}\ \isaconst{zsx{\isacharunderscore}{\kern0pt}bic}\ \isavar{{\isasymGamma}}\ {\isacharparenleft}{\kern0pt}\isavar{g{\isadigit{1}}{\isachardot}{\kern0pt}{\isadigit{0}}}\ \isactrlbold {\isasymand}\ \isavar{M}\ \isactrlbold {\isasymor}\ \isavar{g{\isadigit{2}}{\isachardot}{\kern0pt}{\isadigit{0}}}\ \isactrlbold {\isasymand}\ \isavar{E}{\isacharparenright}{\kern0pt}\ \isavar{M}}%
}%
\SNIP{Hybrids-Paper-Statements:thm:zsx-sel2-2-0}{%
\isakeywordONE{thm}\isamarkupfalse%
\ zsx{\isacharunderscore}{\kern0pt}sel{\isadigit{2}}{\isacharunderscore}{\kern0pt}{\isadigit{2}}%
\isanewline%
}%
\SNIP{Hybrids-Paper-Statements:thm:zsx-sel2-2-1}{%
\isa{{\isasymlbrakk}\isavar{{\isasymGamma}}\ {\isasymturnstile}\ \isactrlbold {\isasymnot}\isavar{g{\isadigit{1}}{\isachardot}{\kern0pt}{\isadigit{0}}}{\isacharsemicolon}{\kern0pt}\ \isavar{{\isasymGamma}}\ {\isasymturnstile}\ \isavar{g{\isadigit{2}}{\isachardot}{\kern0pt}{\isadigit{0}}}{\isacharsemicolon}{\kern0pt}\ \isafree{W}\ \isavar{g{\isadigit{1}}{\isachardot}{\kern0pt}{\isadigit{0}}}{\isacharsemicolon}{\kern0pt}\ \isafree{W}\ \isavar{g{\isadigit{2}}{\isachardot}{\kern0pt}{\isadigit{0}}}{\isacharsemicolon}{\kern0pt}\ \isafree{W}\ \isavar{M}{\isacharsemicolon}{\kern0pt}\ \isafree{W}\ \isavar{E}{\isasymrbrakk}\ {\isasymLongrightarrow}\ \isaconst{zsx{\isacharunderscore}{\kern0pt}bic}\ \isavar{{\isasymGamma}}\ {\isacharparenleft}{\kern0pt}\isavar{g{\isadigit{1}}{\isachardot}{\kern0pt}{\isadigit{0}}}\ \isactrlbold {\isasymand}\ \isavar{M}\ \isactrlbold {\isasymor}\ \isavar{g{\isadigit{2}}{\isachardot}{\kern0pt}{\isadigit{0}}}\ \isactrlbold {\isasymand}\ \isavar{E}{\isacharparenright}{\kern0pt}\ \isavar{E}}%
}%
\SNIP{Hybrids-Paper-Statements:context:fo-env-0}{%
\isakeywordONE{context}\isamarkupfalse%
\ fo{\isacharunderscore}{\kern0pt}env%
}%
\SNIP{Hybrids-Paper-Statements:thm:fe-Ep-S-0}{%
\isakeywordONE{thm}\isamarkupfalse%
\ fe{\isacharunderscore}{\kern0pt}Ep{\isacharunderscore}{\kern0pt}S%
\isanewline%
}%
\SNIP{Hybrids-Paper-Statements:thm:fe-Ep-S-1}{%
\isa{{\isasymlbrakk}\isavar{{\isasymGamma}}\ {\isasymturnstile}\ \isafree{Dm}\ \isavar{x}{\isacharsemicolon}{\kern0pt}\ \isavar{{\isasymGamma}}\ {\isasymturnstile}\ \isafree{Dm}\ \isavar{e}{\isasymrbrakk}\ {\isasymLongrightarrow}\ \isavar{{\isasymGamma}}\ {\isasymturnstile}\ \isafree{Dm}\ {\isacharparenleft}{\kern0pt}\isafree{Ep}\ \isavar{x}\ \isavar{e}{\isacharparenright}{\kern0pt}}%
}%
\SNIP{Hybrids-Paper-Statements:thm:fe-prj0-Ep-0}{%
\isakeywordONE{thm}\isamarkupfalse%
\ fe{\isacharunderscore}{\kern0pt}prj{\isadigit{0}}{\isacharunderscore}{\kern0pt}Ep%
\isanewline%
}%
\SNIP{Hybrids-Paper-Statements:thm:fe-prj0-Ep-1}{%
\isa{{\isasymlbrakk}\isaconst{wfcW}\ \isafree{W}\ \isavar{{\isasymGamma}}{\isacharsemicolon}{\kern0pt}\ \isavar{{\isasymGamma}}\ {\isasymturnstile}\ \isafree{Dm}\ \isavar{x}{\isacharsemicolon}{\kern0pt}\ \isavar{{\isasymGamma}}\ {\isasymturnstile}\ \isafree{Dm}\ \isavar{e}{\isasymrbrakk}\ {\isasymLongrightarrow}\ \isavar{{\isasymGamma}}\ {\isasymturnstile}\ \isafree{Eq}\ {\isacharparenleft}{\kern0pt}\isaconst{prj}\ \isactrlbold {\isadigit{0}}\ {\isacharparenleft}{\kern0pt}\isafree{Ep}\ \isavar{x}\ \isavar{e}{\isacharparenright}{\kern0pt}{\isacharparenright}{\kern0pt}\ \isavar{x}}%
}%
\SNIP{Hybrids-Paper-Statements:thm:fe-prj-num-Ep-0}{%
\isakeywordONE{thm}\isamarkupfalse%
\ fe{\isacharunderscore}{\kern0pt}prj{\isacharunderscore}{\kern0pt}num{\isacharunderscore}{\kern0pt}Ep%
\isanewline%
}%
\SNIP{Hybrids-Paper-Statements:thm:fe-prj-num-Ep-1}{%
\isa{{\isasymlbrakk}\isaconst{wfcW}\ \isafree{W}\ \isavar{{\isasymGamma}}{\isacharsemicolon}{\kern0pt}\ \isavar{{\isasymGamma}}\ {\isasymturnstile}\ \isafree{Dm}\ \isavar{x}{\isacharsemicolon}{\kern0pt}\ \isavar{{\isasymGamma}}\ {\isasymturnstile}\ \isafree{Dm}\ \isavar{e}{\isasymrbrakk}\ {\isasymLongrightarrow}\ \isavar{{\isasymGamma}}\ {\isasymturnstile}\ \isafree{Eq}\ {\isacharparenleft}{\kern0pt}\isaconst{prj}\ {\isacharparenleft}{\kern0pt}\isactrlbold S\ {\isacharparenleft}{\kern0pt}\isactrlbold n\isavar{n}{\isacharparenright}{\kern0pt}{\isacharparenright}{\kern0pt}\ {\isacharparenleft}{\kern0pt}\isafree{Ep}\ \isavar{x}\ \isavar{e}{\isacharparenright}{\kern0pt}{\isacharparenright}{\kern0pt}\ {\isacharparenleft}{\kern0pt}\isaconst{prj}\ {\isacharparenleft}{\kern0pt}\isactrlbold n\isavar{n}{\isacharparenright}{\kern0pt}\ \isavar{e}{\isacharparenright}{\kern0pt}}%
}%
\SNIP{Hybrids-Paper-Statements:context:fo-env-rec-0}{%
\isakeywordONE{context}\isamarkupfalse%
\ fo{\isacharunderscore}{\kern0pt}env{\isacharunderscore}{\kern0pt}rec%
}%
\SNIP{Hybrids-Paper-Statements:thm:fe-prj-S'-0}{%
\isakeywordONE{thm}\isamarkupfalse%
\ fe{\isacharunderscore}{\kern0pt}prj{\isacharunderscore}{\kern0pt}S{\isacharprime}{\kern0pt}%
\isanewline%
}%
\SNIP{Hybrids-Paper-Statements:thm:fe-prj-S'-1}{%
\isa{{\isasymlbrakk}\isaconst{wfcW}\ \isafree{W}\ \isavar{{\isasymGamma}}{\isacharsemicolon}{\kern0pt}\ \isavar{{\isasymGamma}}\ {\isasymturnstile}\ \isafree{Dm}\ \isavar{e}{\isacharsemicolon}{\kern0pt}\ \isavar{{\isasymGamma}}\ {\isasymturnstile}\ \isavar{i}\ \isactrlbold N{\isasymrbrakk}\ {\isasymLongrightarrow}\ \isavar{{\isasymGamma}}\ {\isasymturnstile}\ \isafree{Dm}\ {\isacharparenleft}{\kern0pt}\isaconst{prj}\ \isavar{i}\ \isavar{e}{\isacharparenright}{\kern0pt}}%
}%
\SNIP{Hybrids-Paper-Statements:context:gcalc+3-0}{%
\isakeywordONE{context}\isamarkupfalse%
\ gcalc%
}%
\SNIP{Hybrids-Paper-Statements:thm:g-via2-0}{%
\isakeywordONE{thm}\isamarkupfalse%
\ g{\isacharunderscore}{\kern0pt}via{\isadigit{2}}%
\isanewline%
}%
\SNIP{Hybrids-Paper-Statements:thm:g-via2-1}{%
\isa{{\isasymlbrakk}{\isasymAnd}\isabound{{\isasymDelta}}{\isachardot}{\kern0pt}\ {\isasymlbrakk}\isaconst{prf{\isacharunderscore}{\kern0pt}derives{\isachardot}{\kern0pt}entails}\ \isaconst{rga{\isachardot}{\kern0pt}derives}\ \isabound{{\isasymDelta}}\ \isavar{a}{\isacharsemicolon}{\kern0pt}\ \isaconst{prf{\isacharunderscore}{\kern0pt}derives{\isachardot}{\kern0pt}entails}\ \isaconst{rga{\isachardot}{\kern0pt}derives}\ \isabound{{\isasymDelta}}\ \isavar{b}{\isasymrbrakk}\ {\isasymLongrightarrow}\ \isaconst{prf{\isacharunderscore}{\kern0pt}derives{\isachardot}{\kern0pt}entails}\ \isaconst{rga{\isachardot}{\kern0pt}derives}\ \isabound{{\isasymDelta}}\ \isavar{c}{\isacharsemicolon}{\kern0pt}\ \isavar{{\isasymGamma}}\ {\isasymturnstile}\ \isavar{a}{\isacharsemicolon}{\kern0pt}\ \isavar{{\isasymGamma}}\ {\isasymturnstile}\ \isavar{b}{\isasymrbrakk}\ {\isasymLongrightarrow}\ \isavar{{\isasymGamma}}\ {\isasymturnstile}\ \isavar{c}}%
}%
\SNIP{Hybrids-Paper-Statements:thm:gmk-cm-val-fun-0}{%
\isakeywordONE{thm}\isamarkupfalse%
\ gmk{\isacharunderscore}{\kern0pt}cm{\isacharunderscore}{\kern0pt}val{\isacharunderscore}{\kern0pt}fun%
\isanewline%
}%
\SNIP{Hybrids-Paper-Statements:thm:gmk-cm-val-fun-1}{%
\isa{{\isasymlbrakk}\isavar{{\isasymGamma}}\ {\isasymturnstile}\ \isavar{c}\ \isactrlbold N{\isacharsemicolon}{\kern0pt}\ \isavar{{\isasymGamma}}\ {\isasymturnstile}\ \isavar{v}\ \isactrlbold N{\isacharsemicolon}{\kern0pt}\ \isavar{{\isasymGamma}}\ {\isasymturnstile}\ \isavar{w}\ \isactrlbold N{\isacharsemicolon}{\kern0pt}\ \isavar{{\isasymGamma}}\ {\isasymturnstile}\ \isaconst{rga{\isachardot}{\kern0pt}cmVal}\ \isavar{c}\ \isavar{v}{\isacharsemicolon}{\kern0pt}\ \isavar{{\isasymGamma}}\ {\isasymturnstile}\ \isaconst{rga{\isachardot}{\kern0pt}cmVal}\ \isavar{c}\ \isavar{w}{\isasymrbrakk}\ {\isasymLongrightarrow}\ \isavar{{\isasymGamma}}\ {\isasymturnstile}\ \isavar{v}\ \isactrlbold {\isacharequal}{\kern0pt}\ \isavar{w}}%
}%
\SNIP{Hybrids-Paper-Statements:thm:gmk-cpFst-N-0}{%
\isakeywordONE{thm}\isamarkupfalse%
\ gmk{\isacharunderscore}{\kern0pt}cpFst{\isacharunderscore}{\kern0pt}N%
\isanewline%
}%
\SNIP{Hybrids-Paper-Statements:thm:gmk-cpFst-N-1}{%
\isa{\isavar{{\isasymGamma}}\ {\isasymturnstile}\ \isavar{c}\ \isactrlbold N\ {\isasymLongrightarrow}\ \isavar{{\isasymGamma}}\ {\isasymturnstile}\ \isaconst{rga{\isachardot}{\kern0pt}cpFst}\ \isavar{c}\ \isactrlbold N}%
}%
\SNIP{Hybrids-Paper-Statements:thm:gmk-cpSnd-N-0}{%
\isakeywordONE{thm}\isamarkupfalse%
\ gmk{\isacharunderscore}{\kern0pt}cpSnd{\isacharunderscore}{\kern0pt}N%
\isanewline%
}%
\SNIP{Hybrids-Paper-Statements:thm:gmk-cpSnd-N-1}{%
\isa{\isavar{{\isasymGamma}}\ {\isasymturnstile}\ \isavar{c}\ \isactrlbold N\ {\isasymLongrightarrow}\ \isavar{{\isasymGamma}}\ {\isasymturnstile}\ \isaconst{rga{\isachardot}{\kern0pt}cpSnd}\ \isavar{c}\ \isactrlbold N}%
}%
\SNIP{Hybrids-Paper-Statements:thm:gpg-ex-A2-read-0}{%
\isakeywordONE{thm}\isamarkupfalse%
\ gpg{\isacharunderscore}{\kern0pt}ex{\isacharunderscore}{\kern0pt}A{\isadigit{2}}{\isacharunderscore}{\kern0pt}read%
\isanewline%
}%
\SNIP{Hybrids-Paper-Statements:thm:gpg-ex-A2-read-1}{%
\isa{{\isasymemptyset}\ {\isasymturnstile}\ \isaconst{gpgH{\isachardot}{\kern0pt}gmlUFI{\isachardot}{\kern0pt}gml{\isacharunderscore}{\kern0pt}tT}\ {\isacharparenleft}{\kern0pt}\isaconst{gmlPi}\ \isaconst{gpg{\isacharunderscore}{\kern0pt}ex{\isacharunderscore}{\kern0pt}F{\isadigit{2}}}\ {\isacharparenleft}{\kern0pt}\isaconst{gmlFin}\ {\isadigit{2}}{\isacharparenright}{\kern0pt}{\isacharparenright}{\kern0pt}\ \isactrlbold N\isasep\isanewline%
}%
\SNIP{Hybrids-Paper-Statements:thm:gpg-ex-A2-read-2}{%
{\isasymemptyset}\ {\isasymturnstile}\ \isaconst{rga{\isachardot}{\kern0pt}hfMem}\ {\isacharparenleft}{\kern0pt}\isaconst{gpgH{\isachardot}{\kern0pt}gmlUFI{\isachardot}{\kern0pt}gml{\isacharunderscore}{\kern0pt}tO}\ \isaconst{gpg{\isacharunderscore}{\kern0pt}ex{\isacharunderscore}{\kern0pt}A{\isadigit{2}}}{\isacharparenright}{\kern0pt}\ {\isacharparenleft}{\kern0pt}\isaconst{gpgH{\isachardot}{\kern0pt}gmlUFI{\isachardot}{\kern0pt}gml{\isacharunderscore}{\kern0pt}tT}\ {\isacharparenleft}{\kern0pt}\isaconst{gmlPi}\ \isaconst{gpg{\isacharunderscore}{\kern0pt}ex{\isacharunderscore}{\kern0pt}F{\isadigit{2}}}\ {\isacharparenleft}{\kern0pt}\isaconst{gmlFin}\ {\isadigit{2}}{\isacharparenright}{\kern0pt}{\isacharparenright}{\kern0pt}{\isacharparenright}{\kern0pt}}%
}%
\SNIP{Hybrids-Paper-Statements:thm:gpg-fin-interp-hf-0}{%
\isakeywordONE{thm}\isamarkupfalse%
\ gpg{\isacharunderscore}{\kern0pt}fin{\isacharunderscore}{\kern0pt}interp{\isacharunderscore}{\kern0pt}hf%
\isanewline%
}%
\SNIP{Hybrids-Paper-Statements:thm:gpg-fin-interp-hf-1}{%
\isa{\isaconst{gml{\isacharunderscore}{\kern0pt}der{\isacharunderscore}{\kern0pt}fin}\ \isavar{J}\ {\isasymLongrightarrow}\ \isaconst{gpgH{\isachardot}{\kern0pt}gmlF{\isachardot}{\kern0pt}gmlRF{\isachardot}{\kern0pt}gml{\isacharunderscore}{\kern0pt}holds}\ \isavar{J}}%
}%
\SNIP{Hybrids-Paper-Statements:thm:hc-body-I-0}{%
\isakeywordONE{thm}\isamarkupfalse%
\ hc{\isacharunderscore}{\kern0pt}body{\isacharunderscore}{\kern0pt}I%
\isanewline%
}%
\SNIP{Hybrids-Paper-Statements:thm:hc-body-I-1}{%
\isa{{\isasymlbrakk}\isaconst{wfc}\ \isavar{{\isasymGamma}}{\isacharsemicolon}{\kern0pt}\ {\isasymAnd}\isabound{{\isasymDelta}}\ \isabound{n}{\isachardot}{\kern0pt}\ {\isasymlbrakk}\isaconst{wfc}\ \isabound{{\isasymDelta}}{\isacharsemicolon}{\kern0pt}\ {\isasymAnd}\isabound{{\isasymphi}}{\isachardot}{\kern0pt}\ \isavar{{\isasymGamma}}\ {\isasymturnstile}\ \isabound{{\isasymphi}}\ {\isasymLongrightarrow}\ \isabound{{\isasymDelta}}\ {\isasymturnstile}\ \isabound{{\isasymphi}}{\isacharsemicolon}{\kern0pt}\ \isabound{{\isasymDelta}}\ {\isasymturnstile}\ \isabound{n}\ \isactrlbold N{\isasymrbrakk}\ {\isasymLongrightarrow}\ \isabound{{\isasymDelta}}\ {\isasymturnstile}\ \isaconst{case{\isacharunderscore}{\kern0pt}nat}\ \isabound{n}\ {\isacharparenleft}{\kern0pt}\isaconst{rga{\isachardot}{\kern0pt}wtEnvQ}\ \isavar{Q}\ \isavar{x}{\isacharparenright}{\kern0pt}\ {\isasymdownharpoonleft}\ \isaconst{rga{\isachardot}{\kern0pt}hcBb}{\isasymrbrakk}\ {\isasymLongrightarrow}\ \isavar{{\isasymGamma}}\ {\isasymturnstile}\ \isaconst{rga{\isachardot}{\kern0pt}wtEnvQ}\ \isavar{Q}\ \isavar{x}\ {\isasymdownharpoonleft}\ \isaconst{rga{\isachardot}{\kern0pt}hcB}}%
}%
\SNIP{Hybrids-Paper-Statements:thm:hc-br-mem-I-0}{%
\isakeywordONE{thm}\isamarkupfalse%
\ hc{\isacharunderscore}{\kern0pt}br{\isacharunderscore}{\kern0pt}mem{\isacharunderscore}{\kern0pt}I%
\isanewline%
}%
\SNIP{Hybrids-Paper-Statements:thm:hc-br-mem-I-1}{%
\isa{{\isasymlbrakk}\isavar{{\isasymGamma}}\ {\isasymturnstile}\ \isavar{m}\ \isactrlbold N{\isacharsemicolon}{\kern0pt}\ \isavar{{\isasymGamma}}\ {\isasymturnstile}\ \isaconst{rga{\isachardot}{\kern0pt}hcD}\ \isavar{x}\ \isavar{n}\ \isactrlbold {\isacharequal}{\kern0pt}\ \isactrlbold S\ {\isacharparenleft}{\kern0pt}\isactrlbold S\ \isavar{m}{\isacharparenright}{\kern0pt}{\isacharsemicolon}{\kern0pt}\ \isavar{{\isasymGamma}}\ {\isasymturnstile}\ \isavar{Q}\ \isactrlbold {\isasymcdot}\ \isavar{m}{\isasymrbrakk}\ {\isasymLongrightarrow}\ \isavar{{\isasymGamma}}\ {\isasymturnstile}\ \isaconst{case{\isacharunderscore}{\kern0pt}nat}\ \isavar{n}\ {\isacharparenleft}{\kern0pt}\isaconst{rga{\isachardot}{\kern0pt}wtEnvQ}\ \isavar{Q}\ \isavar{x}{\isacharparenright}{\kern0pt}\ {\isasymdownharpoonleft}\ \isaconst{rga{\isachardot}{\kern0pt}hcBb}}%
}%
\SNIP{Hybrids-Paper-Statements:thm:hc-br-skip-I-0}{%
\isakeywordONE{thm}\isamarkupfalse%
\ hc{\isacharunderscore}{\kern0pt}br{\isacharunderscore}{\kern0pt}skip{\isacharunderscore}{\kern0pt}I%
\isanewline%
}%
\SNIP{Hybrids-Paper-Statements:thm:hc-br-skip-I-1}{%
\isa{{\isasymlbrakk}\isavar{{\isasymGamma}}\ {\isasymturnstile}\ \isaconst{rga{\isachardot}{\kern0pt}hcD}\ \isavar{x}\ \isavar{n}\ \isactrlbold {\isacharequal}{\kern0pt}\ \isactrlbold S\ \isactrlbold {\isadigit{0}}{\isacharsemicolon}{\kern0pt}\ \isaconst{wft}\ \isavar{Q}{\isasymrbrakk}\ {\isasymLongrightarrow}\ \isavar{{\isasymGamma}}\ {\isasymturnstile}\ \isaconst{case{\isacharunderscore}{\kern0pt}nat}\ \isavar{n}\ {\isacharparenleft}{\kern0pt}\isaconst{rga{\isachardot}{\kern0pt}wtEnvQ}\ \isavar{Q}\ \isavar{x}{\isacharparenright}{\kern0pt}\ {\isasymdownharpoonleft}\ \isaconst{rga{\isachardot}{\kern0pt}hcBb}}%
}%
\SNIP{Hybrids-Paper-Statements:thm:hc-empty-0}{%
\isakeywordONE{thm}\isamarkupfalse%
\ hc{\isacharunderscore}{\kern0pt}empty%
\isanewline%
}%
\SNIP{Hybrids-Paper-Statements:thm:hc-empty-1}{%
\isa{\isaconst{wfc}\ \isavar{{\isasymGamma}}\ {\isasymLongrightarrow}\ \isavar{{\isasymGamma}}\ {\isasymturnstile}\ \isaconst{rga{\isachardot}{\kern0pt}trmHC}\ \isactrlbold {\isasymcdot}\ \isaconst{rga{\isachardot}{\kern0pt}hcEmpty}}%
}%
\SNIP{Hybrids-Paper-Statements:thm:hc-intro-0}{%
\isakeywordONE{thm}\isamarkupfalse%
\ hc{\isacharunderscore}{\kern0pt}intro%
\isanewline%
}%
\SNIP{Hybrids-Paper-Statements:thm:hc-intro-1}{%
\isa{{\isasymlbrakk}\isavar{{\isasymGamma}}\ {\isasymturnstile}\ \isavar{x}\ \isactrlbold N{\isacharsemicolon}{\kern0pt}\ \isavar{{\isasymGamma}}\ {\isasymturnstile}\ \isaconst{wtH{\isachardot}{\kern0pt}wEnv}\ \isavar{x}\ {\isasymdownharpoonleft}\ \isaconst{rga{\isachardot}{\kern0pt}hcB}{\isasymrbrakk}\ {\isasymLongrightarrow}\ \isavar{{\isasymGamma}}\ {\isasymturnstile}\ \isaconst{rga{\isachardot}{\kern0pt}trmHC}\ \isactrlbold {\isasymcdot}\ \isavar{x}}%
}%
\SNIP{Hybrids-Paper-Statements:thm:hc-mem-E-0}{%
\isakeywordONE{thm}\isamarkupfalse%
\ hc{\isacharunderscore}{\kern0pt}mem{\isacharunderscore}{\kern0pt}E%
\isanewline%
}%
\SNIP{Hybrids-Paper-Statements:thm:hc-mem-E-1}{%
\isa{{\isasymlbrakk}\isaconst{wfc}\ \isavar{{\isasymGamma}}{\isacharsemicolon}{\kern0pt}\ \isavar{{\isasymGamma}}\ {\isasymturnstile}\ \isaconst{rga{\isachardot}{\kern0pt}hcMem}\ \isavar{y}\ \isavar{x}{\isacharsemicolon}{\kern0pt}\ \isaconst{wft}\ \isavar{c}{\isacharsemicolon}{\kern0pt}\ {\isasymAnd}\isabound{{\isasymDelta}}\ \isabound{n}{\isachardot}{\kern0pt}\ {\isasymlbrakk}\isaconst{wfc}\ \isabound{{\isasymDelta}}{\isacharsemicolon}{\kern0pt}\ {\isasymAnd}\isabound{{\isasymphi}}{\isachardot}{\kern0pt}\ \isavar{{\isasymGamma}}\ {\isasymturnstile}\ \isabound{{\isasymphi}}\ {\isasymLongrightarrow}\ \isabound{{\isasymDelta}}\ {\isasymturnstile}\ \isabound{{\isasymphi}}{\isacharsemicolon}{\kern0pt}\ \isabound{{\isasymDelta}}\ {\isasymturnstile}\ \isabound{n}\ \isactrlbold N{\isacharsemicolon}{\kern0pt}\ \isabound{{\isasymDelta}}\ {\isasymturnstile}\ \isaconst{rga{\isachardot}{\kern0pt}hcD}\ \isavar{x}\ \isabound{n}\ \isactrlbold {\isacharequal}{\kern0pt}\ \isactrlbold S\ {\isacharparenleft}{\kern0pt}\isactrlbold S\ \isavar{y}{\isacharparenright}{\kern0pt}{\isasymrbrakk}\ {\isasymLongrightarrow}\ \isabound{{\isasymDelta}}\ {\isasymturnstile}\ \isavar{c}{\isasymrbrakk}\ {\isasymLongrightarrow}\ \isavar{{\isasymGamma}}\ {\isasymturnstile}\ \isavar{c}}%
}%
\SNIP{Hybrids-Paper-Statements:thm:hc-mem-I-0}{%
\isakeywordONE{thm}\isamarkupfalse%
\ hc{\isacharunderscore}{\kern0pt}mem{\isacharunderscore}{\kern0pt}I%
\isanewline%
}%
\SNIP{Hybrids-Paper-Statements:thm:hc-mem-I-1}{%
\isa{{\isasymlbrakk}\isavar{{\isasymGamma}}\ {\isasymturnstile}\ \isavar{n}\ \isactrlbold N{\isacharsemicolon}{\kern0pt}\ \isavar{{\isasymGamma}}\ {\isasymturnstile}\ \isaconst{rga{\isachardot}{\kern0pt}hcD}\ \isavar{x}\ \isavar{n}\ \isactrlbold {\isacharequal}{\kern0pt}\ \isactrlbold S\ {\isacharparenleft}{\kern0pt}\isactrlbold S\ \isavar{y}{\isacharparenright}{\kern0pt}{\isasymrbrakk}\ {\isasymLongrightarrow}\ \isavar{{\isasymGamma}}\ {\isasymturnstile}\ \isaconst{rga{\isachardot}{\kern0pt}hcMem}\ \isavar{y}\ \isavar{x}}%
}%
\SNIP{Hybrids-Paper-Statements:thm:hc-neq-I-0}{%
\isakeywordONE{thm}\isamarkupfalse%
\ hc{\isacharunderscore}{\kern0pt}neq{\isacharunderscore}{\kern0pt}I%
\isanewline%
}%
\SNIP{Hybrids-Paper-Statements:thm:hc-neq-I-1}{%
\isa{{\isasymlbrakk}\isaconst{wfc}\ \isavar{{\isasymGamma}}{\isacharsemicolon}{\kern0pt}\ \isavar{{\isasymGamma}}\ {\isasymturnstile}\ \isavar{a}\ \isactrlbold N{\isacharsemicolon}{\kern0pt}\ \isavar{{\isasymGamma}}\ {\isasymturnstile}\ \isavar{b}\ \isactrlbold N{\isacharsemicolon}{\kern0pt}\ {\isasymAnd}\isabound{{\isasymDelta}}{\isachardot}{\kern0pt}\ {\isasymlbrakk}\isaconst{wfc}\ \isabound{{\isasymDelta}}{\isacharsemicolon}{\kern0pt}\ {\isasymAnd}\isabound{{\isasymphi}}{\isachardot}{\kern0pt}\ \isavar{{\isasymGamma}}\ {\isasymturnstile}\ \isabound{{\isasymphi}}\ {\isasymLongrightarrow}\ \isabound{{\isasymDelta}}\ {\isasymturnstile}\ \isabound{{\isasymphi}}{\isacharsemicolon}{\kern0pt}\ \isabound{{\isasymDelta}}\ {\isasymturnstile}\ \isavar{a}\ \isactrlbold {\isacharequal}{\kern0pt}\ \isavar{b}{\isasymrbrakk}\ {\isasymLongrightarrow}\ \isabound{{\isasymDelta}}\ {\isasymturnstile}\ \isactrlbold {\isasymnot}\isavar{a}\ \isactrlbold {\isacharequal}{\kern0pt}\ \isavar{b}{\isasymrbrakk}\ {\isasymLongrightarrow}\ \isavar{{\isasymGamma}}\ {\isasymturnstile}\ \isactrlbold {\isasymnot}\isavar{a}\ \isactrlbold {\isacharequal}{\kern0pt}\ \isavar{b}}%
}%
\SNIP{Hybrids-Paper-Statements:thm:hc-skip-clash-0}{%
\isakeywordONE{thm}\isamarkupfalse%
\ hc{\isacharunderscore}{\kern0pt}skip{\isacharunderscore}{\kern0pt}clash%
\isanewline%
}%
\SNIP{Hybrids-Paper-Statements:thm:hc-skip-clash-1}{%
\isa{{\isasymlbrakk}\isavar{{\isasymGamma}}\ {\isasymturnstile}\ \isactrlbold S\ \isactrlbold {\isadigit{0}}\ \isactrlbold {\isacharequal}{\kern0pt}\ \isactrlbold S\ {\isacharparenleft}{\kern0pt}\isactrlbold S\ \isavar{y}{\isacharparenright}{\kern0pt}{\isacharsemicolon}{\kern0pt}\ \isavar{{\isasymGamma}}\ {\isasymturnstile}\ \isavar{y}\ \isactrlbold N{\isacharsemicolon}{\kern0pt}\ \isaconst{wft}\ \isavar{c}{\isasymrbrakk}\ {\isasymLongrightarrow}\ \isavar{{\isasymGamma}}\ {\isasymturnstile}\ \isavar{c}}%
}%
\SNIP{Hybrids-Paper-Statements:thm:pgf2-mem-E-0}{%
\isakeywordONE{thm}\isamarkupfalse%
\ pgf{\isadigit{2}}{\isacharunderscore}{\kern0pt}mem{\isacharunderscore}{\kern0pt}E%
\isanewline%
}%
\SNIP{Hybrids-Paper-Statements:thm:pgf2-mem-E-1}{%
\isa{{\isasymlbrakk}\isaconst{wfc}\ \isavar{{\isasymGamma}}{\isacharsemicolon}{\kern0pt}\ \isavar{{\isasymGamma}}\ {\isasymturnstile}\ \isaconst{rga{\isachardot}{\kern0pt}hcMem}\ \isaconst{rga{\isachardot}{\kern0pt}hcEmpty}\ {\isacharparenleft}{\kern0pt}\isaconst{rga{\isachardot}{\kern0pt}pgfC{\isadigit{2}}}\ {\isacharparenleft}{\kern0pt}\isactrlbold n\isavar{x}{\isacharparenright}{\kern0pt}{\isacharparenright}{\kern0pt}{\isasymrbrakk}\ {\isasymLongrightarrow}\ \isavar{{\isasymGamma}}\ {\isasymturnstile}\ \isactrlbold {\isasymnot}\isactrlbold A\ \isactrlbold {\isasymcdot}\ \isaconst{rga{\isachardot}{\kern0pt}ofam}\ \isavar{x}}%
}%
\SNIP{Hybrids-Paper-Statements:thm:pgf2-mem-I-0}{%
\isakeywordONE{thm}\isamarkupfalse%
\ pgf{\isadigit{2}}{\isacharunderscore}{\kern0pt}mem{\isacharunderscore}{\kern0pt}I%
\isanewline%
}%
\SNIP{Hybrids-Paper-Statements:thm:pgf2-mem-I-1}{%
\isa{\isavar{{\isasymGamma}}\ {\isasymturnstile}\ \isactrlbold {\isasymnot}\isactrlbold A\ \isactrlbold {\isasymcdot}\ \isaconst{rga{\isachardot}{\kern0pt}ofam}\ \isavar{x}\ {\isasymLongrightarrow}\ \isavar{{\isasymGamma}}\ {\isasymturnstile}\ \isaconst{rga{\isachardot}{\kern0pt}hcMem}\ \isaconst{rga{\isachardot}{\kern0pt}hcEmpty}\ {\isacharparenleft}{\kern0pt}\isaconst{rga{\isachardot}{\kern0pt}pgfC{\isadigit{2}}}\ {\isacharparenleft}{\kern0pt}\isactrlbold n\isavar{x}{\isacharparenright}{\kern0pt}{\isacharparenright}{\kern0pt}}%
}%
\SNIP{Hybrids-Paper-Statements:thm:pgf2-nmem-E-0}{%
\isakeywordONE{thm}\isamarkupfalse%
\ pgf{\isadigit{2}}{\isacharunderscore}{\kern0pt}nmem{\isacharunderscore}{\kern0pt}E%
\isanewline%
}%
\SNIP{Hybrids-Paper-Statements:thm:pgf2-nmem-E-1}{%
\isa{{\isasymlbrakk}\isaconst{wfc}\ \isavar{{\isasymGamma}}{\isacharsemicolon}{\kern0pt}\ \isavar{{\isasymGamma}}\ {\isasymturnstile}\ \isactrlbold {\isasymnot}\isaconst{rga{\isachardot}{\kern0pt}hcMem}\ \isaconst{rga{\isachardot}{\kern0pt}hcEmpty}\ {\isacharparenleft}{\kern0pt}\isaconst{rga{\isachardot}{\kern0pt}pgfC{\isadigit{2}}}\ {\isacharparenleft}{\kern0pt}\isactrlbold n\isavar{x}{\isacharparenright}{\kern0pt}{\isacharparenright}{\kern0pt}{\isasymrbrakk}\ {\isasymLongrightarrow}\ \isavar{{\isasymGamma}}\ {\isasymturnstile}\ \isactrlbold A\ \isactrlbold {\isasymcdot}\ \isaconst{rga{\isachardot}{\kern0pt}ofam}\ \isavar{x}}%
}%
\SNIP{Hybrids-Paper-Statements:thm:pgf2-nmem-I-0}{%
\isakeywordONE{thm}\isamarkupfalse%
\ pgf{\isadigit{2}}{\isacharunderscore}{\kern0pt}nmem{\isacharunderscore}{\kern0pt}I%
\isanewline%
}%
\SNIP{Hybrids-Paper-Statements:thm:pgf2-nmem-I-1}{%
\isa{{\isasymlbrakk}\isaconst{wfc}\ \isavar{{\isasymGamma}}{\isacharsemicolon}{\kern0pt}\ \isavar{{\isasymGamma}}\ {\isasymturnstile}\ \isactrlbold A\ \isactrlbold {\isasymcdot}\ \isaconst{rga{\isachardot}{\kern0pt}ofam}\ \isavar{x}{\isasymrbrakk}\ {\isasymLongrightarrow}\ \isavar{{\isasymGamma}}\ {\isasymturnstile}\ \isactrlbold {\isasymnot}\isaconst{rga{\isachardot}{\kern0pt}hcMem}\ \isaconst{rga{\isachardot}{\kern0pt}hcEmpty}\ {\isacharparenleft}{\kern0pt}\isaconst{rga{\isachardot}{\kern0pt}pgfC{\isadigit{2}}}\ {\isacharparenleft}{\kern0pt}\isactrlbold n\isavar{x}{\isacharparenright}{\kern0pt}{\isacharparenright}{\kern0pt}}%
}%
\SNIP{Hybrids-Paper-Statements:thm:pgf-mem-E-0}{%
\isakeywordONE{thm}\isamarkupfalse%
\ pgf{\isacharunderscore}{\kern0pt}mem{\isacharunderscore}{\kern0pt}E%
\isanewline%
}%
\SNIP{Hybrids-Paper-Statements:thm:pgf-mem-E-1}{%
\isa{{\isasymlbrakk}\isaconst{wfc}\ \isavar{{\isasymGamma}}{\isacharsemicolon}{\kern0pt}\ \isavar{{\isasymGamma}}\ {\isasymturnstile}\ \isaconst{rga{\isachardot}{\kern0pt}hcMem}\ \isactrlbold {\isadigit{0}}\ {\isacharparenleft}{\kern0pt}\isaconst{rga{\isachardot}{\kern0pt}pgfC}\ {\isacharparenleft}{\kern0pt}\isactrlbold n\isavar{x}{\isacharparenright}{\kern0pt}{\isacharparenright}{\kern0pt}{\isasymrbrakk}\ {\isasymLongrightarrow}\ \isavar{{\isasymGamma}}\ {\isasymturnstile}\ \isactrlbold {\isasymnot}\isactrlbold A\ \isactrlbold {\isasymcdot}\ \isaconst{rga{\isachardot}{\kern0pt}ofam}\ \isavar{x}}%
}%
\SNIP{Hybrids-Paper-Statements:thm:pgf-t-N-g-0}{%
\isakeywordONE{thm}\isamarkupfalse%
\ pgf{\isacharunderscore}{\kern0pt}t{\isacharunderscore}{\kern0pt}N{\isacharunderscore}{\kern0pt}g%
\isanewline%
}%
\SNIP{Hybrids-Paper-Statements:thm:pgf-t-N-g-1}{%
\isa{\isavar{{\isasymGamma}}\ {\isasymturnstile}\ \isavar{n}\ \isactrlbold N\ {\isasymLongrightarrow}\ \isavar{{\isasymGamma}}\ {\isasymturnstile}\ \isaconst{rga{\isachardot}{\kern0pt}cmp}\ \isaconst{sfiApp}\ \isactrlbold {\isasymcdot}\ {\isacharparenleft}{\kern0pt}\isactrlbold n{\isasymlangle}\isavar{x}{\isacharcomma}{\kern0pt}\isavar{x}{\isasymrangle}{\isacharparenright}{\kern0pt}\ \isactrlbold {\isasymcdot}\ \isavar{n}\ \isactrlbold N}%
}%
\SNIP{Hybrids-Paper-Statements:thm:g-via0-0}{%
\isakeywordONE{thm}\isamarkupfalse%
\ g{\isacharunderscore}{\kern0pt}via{\isadigit{0}}%
\isanewline%
}%
\SNIP{Hybrids-Paper-Statements:thm:g-via0-1}{%
\isa{{\isacharparenleft}{\kern0pt}{\isasymAnd}\isabound{{\isasymDelta}}{\isachardot}{\kern0pt}\ \isaconst{prf{\isacharunderscore}{\kern0pt}derives{\isachardot}{\kern0pt}entails}\ \isaconst{rga{\isachardot}{\kern0pt}derives}\ \isabound{{\isasymDelta}}\ \isavar{c}{\isacharparenright}{\kern0pt}\ {\isasymLongrightarrow}\ \isavar{{\isasymGamma}}\ {\isasymturnstile}\ \isavar{c}}%
}%
\SNIP{Hybrids-Paper-Statements:thm:g-wff-0}{%
\isakeywordONE{thm}\isamarkupfalse%
\ g{\isacharunderscore}{\kern0pt}wff%
\isanewline%
}%
\SNIP{Hybrids-Paper-Statements:thm:g-wff-1}{%
\isa{\isavar{{\isasymGamma}}\ {\isasymturnstile}\ \isavar{c}\ {\isasymLongrightarrow}\ \isaconst{wft}\ \isavar{c}}%
}%
\SNIP{Hybrids-Paper-Statements:thm:ir-allE+2-0}{%
\isakeywordONE{thm}\isamarkupfalse%
\ ir{\isacharunderscore}{\kern0pt}allE%
\isanewline%
}%
\SNIP{Hybrids-Paper-Statements:thm:ir-allE+2-1}{%
\isa{{\isasymlbrakk}\isavar{{\isasymGamma}}\ {\isasymturnstile}\ \isactrlbold A\ \isactrlbold {\isasymcdot}\ \isavar{f}{\isacharsemicolon}{\kern0pt}\ \isavar{{\isasymGamma}}\ {\isasymturnstile}\ \isavar{a}\ \isactrlbold N{\isasymrbrakk}\ {\isasymLongrightarrow}\ \isavar{{\isasymGamma}}\ {\isasymturnstile}\ \isavar{f}\ \isactrlbold {\isasymcdot}\ \isavar{a}}%
}%
\SNIP{Hybrids-Paper-Statements:thm:ir-allI+2-0}{%
\isakeywordONE{thm}\isamarkupfalse%
\ ir{\isacharunderscore}{\kern0pt}allI%
\isanewline%
}%
\SNIP{Hybrids-Paper-Statements:thm:ir-allI+2-1}{%
\isa{\isactrlbold v\isactrlsub {\isadigit{0}}\ \isactrlbold N\ {\isasymtriangleright}\ {\isasymupharpoonleft}\isavar{{\isasymGamma}}\ {\isasymturnstile}\ {\isacharparenleft}{\kern0pt}{\isasymupharpoonleft}\isavar{f}{\isacharparenright}{\kern0pt}\ \isactrlbold {\isasymcdot}\ \isactrlbold v\isactrlsub {\isadigit{0}}\ {\isasymLongrightarrow}\ \isavar{{\isasymGamma}}\ {\isasymturnstile}\ \isactrlbold A\ \isactrlbold {\isasymcdot}\ \isavar{f}}%
}%
\SNIP{Hybrids-Paper-Statements:thm:ir-allI-open+2-0}{%
\isakeywordONE{thm}\isamarkupfalse%
\ ir{\isacharunderscore}{\kern0pt}allI{\isacharunderscore}{\kern0pt}open%
\isanewline%
}%
\SNIP{Hybrids-Paper-Statements:thm:ir-allI-open+2-1}{%
\isa{\isactrlbold v\isactrlsub {\isadigit{0}}\ \isactrlbold N\ {\isasymtriangleright}\ {\isasymupharpoonleft}\isavar{{\isasymGamma}}\ {\isasymturnstile}\ \isavar{c}\ {\isasymLongrightarrow}\ \isavar{{\isasymGamma}}\ {\isasymturnstile}\ \isactrlbold A\ \isactrlbold {\isasymcdot}\ {\isacharparenleft}{\kern0pt}\isactrlbold {\isasymlambda}\isavar{c}{\isacharparenright}{\kern0pt}}%
}%
\SNIP{Hybrids-Paper-Statements:thm:ir-boolI+2-0}{%
\isakeywordONE{thm}\isamarkupfalse%
\ ir{\isacharunderscore}{\kern0pt}boolI%
\isanewline%
}%
\SNIP{Hybrids-Paper-Statements:thm:ir-boolI+2-1}{%
\isa{\isavar{{\isasymGamma}}\ {\isasymturnstile}\ \isavar{a}\ \isactrlbold {\isasymor}\ \isactrlbold {\isasymnot}\isavar{a}\ {\isasymLongrightarrow}\ \isavar{{\isasymGamma}}\ {\isasymturnstile}\ \isavar{a}\ \isactrlbold B}%
}%
\SNIP{Hybrids-Paper-Statements:thm:ir-conv+2-0}{%
\isakeywordONE{thm}\isamarkupfalse%
\ ir{\isacharunderscore}{\kern0pt}conv%
\isanewline%
}%
\SNIP{Hybrids-Paper-Statements:thm:ir-conv+2-1}{%
\isa{{\isasymlbrakk}\isavar{{\isasymGamma}}\ {\isasymturnstile}\ \isavar{c{\isacharprime}{\kern0pt}}{\isacharsemicolon}{\kern0pt}\ \isaconst{hstep}\ \isavar{c}\ \isavar{c{\isacharprime}{\kern0pt}}{\isasymrbrakk}\ {\isasymLongrightarrow}\ \isavar{{\isasymGamma}}\ {\isasymturnstile}\ \isavar{c}}%
}%
\SNIP{Hybrids-Paper-Statements:thm:ir-convE+2-0}{%
\isakeywordONE{thm}\isamarkupfalse%
\ ir{\isacharunderscore}{\kern0pt}convE%
\isanewline%
}%
\SNIP{Hybrids-Paper-Statements:thm:ir-convE+2-1}{%
\isa{{\isasymlbrakk}\isavar{{\isasymGamma}}\ {\isasymturnstile}\ \isavar{c}{\isacharsemicolon}{\kern0pt}\ \isaconst{hstep}\ \isavar{c}\ \isavar{c{\isacharprime}{\kern0pt}}{\isasymrbrakk}\ {\isasymLongrightarrow}\ \isavar{{\isasymGamma}}\ {\isasymturnstile}\ \isavar{c{\isacharprime}{\kern0pt}}}%
}%
\SNIP{Hybrids-Paper-Statements:thm:ir-conv-neg+2-0}{%
\isakeywordONE{thm}\isamarkupfalse%
\ ir{\isacharunderscore}{\kern0pt}conv{\isacharunderscore}{\kern0pt}neg%
\isanewline%
}%
\SNIP{Hybrids-Paper-Statements:thm:ir-conv-neg+2-1}{%
\isa{{\isasymlbrakk}\isavar{{\isasymGamma}}\ {\isasymturnstile}\ \isactrlbold {\isasymnot}\isavar{c{\isacharprime}{\kern0pt}}{\isacharsemicolon}{\kern0pt}\ \isaconst{hstep}\ \isavar{c}\ \isavar{c{\isacharprime}{\kern0pt}}{\isasymrbrakk}\ {\isasymLongrightarrow}\ \isavar{{\isasymGamma}}\ {\isasymturnstile}\ \isactrlbold {\isasymnot}\isavar{c}}%
}%
\SNIP{Hybrids-Paper-Statements:thm:ir-conv-negE+2-0}{%
\isakeywordONE{thm}\isamarkupfalse%
\ ir{\isacharunderscore}{\kern0pt}conv{\isacharunderscore}{\kern0pt}negE%
\isanewline%
}%
\SNIP{Hybrids-Paper-Statements:thm:ir-conv-negE+2-1}{%
\isa{{\isasymlbrakk}\isavar{{\isasymGamma}}\ {\isasymturnstile}\ \isactrlbold {\isasymnot}\isavar{c}{\isacharsemicolon}{\kern0pt}\ \isaconst{hstep}\ \isavar{c}\ \isavar{c{\isacharprime}{\kern0pt}}{\isasymrbrakk}\ {\isasymLongrightarrow}\ \isavar{{\isasymGamma}}\ {\isasymturnstile}\ \isactrlbold {\isasymnot}\isavar{c{\isacharprime}{\kern0pt}}}%
}%
\SNIP{Hybrids-Paper-Statements:thm:ir-cut+2-0}{%
\isakeywordONE{thm}\isamarkupfalse%
\ ir{\isacharunderscore}{\kern0pt}cut%
\isanewline%
}%
\SNIP{Hybrids-Paper-Statements:thm:ir-cut+2-1}{%
\isa{{\isasymlbrakk}\isavar{{\isasymGamma}}\ {\isasymturnstile}\ \isavar{a}{\isacharsemicolon}{\kern0pt}\ \isavar{a}\ {\isasymtriangleright}\ \isavar{{\isasymGamma}}\ {\isasymturnstile}\ \isavar{c}{\isasymrbrakk}\ {\isasymLongrightarrow}\ \isavar{{\isasymGamma}}\ {\isasymturnstile}\ \isavar{c}}%
}%
\SNIP{Hybrids-Paper-Statements:thm:ir-disjE1+2-0}{%
\isakeywordONE{thm}\isamarkupfalse%
\ ir{\isacharunderscore}{\kern0pt}disjE{\isadigit{1}}%
\isanewline%
}%
\SNIP{Hybrids-Paper-Statements:thm:ir-disjE1+2-1}{%
\isa{{\isasymlbrakk}\isavar{{\isasymGamma}}\ {\isasymturnstile}\ \isavar{a}\ \isactrlbold {\isasymor}\ \isavar{b}{\isacharsemicolon}{\kern0pt}\ \isavar{a}\ {\isasymtriangleright}\ \isavar{{\isasymGamma}}\ {\isasymturnstile}\ \isavar{c}{\isacharsemicolon}{\kern0pt}\ \isavar{b}\ {\isasymtriangleright}\ \isavar{{\isasymGamma}}\ {\isasymturnstile}\ \isavar{c}{\isasymrbrakk}\ {\isasymLongrightarrow}\ \isavar{{\isasymGamma}}\ {\isasymturnstile}\ \isavar{c}}%
}%
\SNIP{Hybrids-Paper-Statements:thm:ir-disjE2+2-0}{%
\isakeywordONE{thm}\isamarkupfalse%
\ ir{\isacharunderscore}{\kern0pt}disjE{\isadigit{2}}%
\isanewline%
}%
\SNIP{Hybrids-Paper-Statements:thm:ir-disjE2+2-1}{%
\isa{\isavar{{\isasymGamma}}\ {\isasymturnstile}\ \isactrlbold {\isasymnot}{\isacharparenleft}{\kern0pt}\isavar{a}\ \isactrlbold {\isasymor}\ \isavar{b}{\isacharparenright}{\kern0pt}\ {\isasymLongrightarrow}\ \isavar{{\isasymGamma}}\ {\isasymturnstile}\ \isactrlbold {\isasymnot}\isavar{a}}%
}%
\SNIP{Hybrids-Paper-Statements:thm:ir-disjE3+2-0}{%
\isakeywordONE{thm}\isamarkupfalse%
\ ir{\isacharunderscore}{\kern0pt}disjE{\isadigit{3}}%
\isanewline%
}%
\SNIP{Hybrids-Paper-Statements:thm:ir-disjE3+2-1}{%
\isa{\isavar{{\isasymGamma}}\ {\isasymturnstile}\ \isactrlbold {\isasymnot}{\isacharparenleft}{\kern0pt}\isavar{a}\ \isactrlbold {\isasymor}\ \isavar{b}{\isacharparenright}{\kern0pt}\ {\isasymLongrightarrow}\ \isavar{{\isasymGamma}}\ {\isasymturnstile}\ \isactrlbold {\isasymnot}\isavar{b}}%
}%
\SNIP{Hybrids-Paper-Statements:thm:ir-disjI1+2-0}{%
\isakeywordONE{thm}\isamarkupfalse%
\ ir{\isacharunderscore}{\kern0pt}disjI{\isadigit{1}}%
\isanewline%
}%
\SNIP{Hybrids-Paper-Statements:thm:ir-disjI1+2-1}{%
\isa{{\isasymlbrakk}\isavar{{\isasymGamma}}\ {\isasymturnstile}\ \isavar{a}{\isacharsemicolon}{\kern0pt}\ \isaconst{wft}\ \isavar{b}{\isasymrbrakk}\ {\isasymLongrightarrow}\ \isavar{{\isasymGamma}}\ {\isasymturnstile}\ \isavar{a}\ \isactrlbold {\isasymor}\ \isavar{b}}%
}%
\SNIP{Hybrids-Paper-Statements:thm:ir-disjI2+2-0}{%
\isakeywordONE{thm}\isamarkupfalse%
\ ir{\isacharunderscore}{\kern0pt}disjI{\isadigit{2}}%
\isanewline%
}%
\SNIP{Hybrids-Paper-Statements:thm:ir-disjI2+2-1}{%
\isa{{\isasymlbrakk}\isavar{{\isasymGamma}}\ {\isasymturnstile}\ \isavar{b}{\isacharsemicolon}{\kern0pt}\ \isaconst{wft}\ \isavar{a}{\isasymrbrakk}\ {\isasymLongrightarrow}\ \isavar{{\isasymGamma}}\ {\isasymturnstile}\ \isavar{a}\ \isactrlbold {\isasymor}\ \isavar{b}}%
}%
\SNIP{Hybrids-Paper-Statements:thm:ir-disjI3+2-0}{%
\isakeywordONE{thm}\isamarkupfalse%
\ ir{\isacharunderscore}{\kern0pt}disjI{\isadigit{3}}%
\isanewline%
}%
\SNIP{Hybrids-Paper-Statements:thm:ir-disjI3+2-1}{%
\isa{{\isasymlbrakk}\isavar{{\isasymGamma}}\ {\isasymturnstile}\ \isactrlbold {\isasymnot}\isavar{a}{\isacharsemicolon}{\kern0pt}\ \isavar{{\isasymGamma}}\ {\isasymturnstile}\ \isactrlbold {\isasymnot}\isavar{b}{\isasymrbrakk}\ {\isasymLongrightarrow}\ \isavar{{\isasymGamma}}\ {\isasymturnstile}\ \isactrlbold {\isasymnot}{\isacharparenleft}{\kern0pt}\isavar{a}\ \isactrlbold {\isasymor}\ \isavar{b}{\isacharparenright}{\kern0pt}}%
}%
\SNIP{Hybrids-Paper-Statements:thm:ir-dnegE+2-0}{%
\isakeywordONE{thm}\isamarkupfalse%
\ ir{\isacharunderscore}{\kern0pt}dnegE%
\isanewline%
}%
\SNIP{Hybrids-Paper-Statements:thm:ir-dnegE+2-1}{%
\isa{\isavar{{\isasymGamma}}\ {\isasymturnstile}\ \isactrlbold {\isasymnot}\isactrlbold {\isasymnot}\isavar{a}\ {\isasymLongrightarrow}\ \isavar{{\isasymGamma}}\ {\isasymturnstile}\ \isavar{a}}%
}%
\SNIP{Hybrids-Paper-Statements:thm:ir-dnegI+2-0}{%
\isakeywordONE{thm}\isamarkupfalse%
\ ir{\isacharunderscore}{\kern0pt}dnegI%
\isanewline%
}%
\SNIP{Hybrids-Paper-Statements:thm:ir-dnegI+2-1}{%
\isa{\isavar{{\isasymGamma}}\ {\isasymturnstile}\ \isavar{a}\ {\isasymLongrightarrow}\ \isavar{{\isasymGamma}}\ {\isasymturnstile}\ \isactrlbold {\isasymnot}\isactrlbold {\isasymnot}\isavar{a}}%
}%
\SNIP{Hybrids-Paper-Statements:thm:ir-eqTI+2-0}{%
\isakeywordONE{thm}\isamarkupfalse%
\ ir{\isacharunderscore}{\kern0pt}eqTI%
\isanewline%
}%
\SNIP{Hybrids-Paper-Statements:thm:ir-eqTI+2-1}{%
\isa{{\isasymlbrakk}\isavar{{\isasymGamma}}\ {\isasymturnstile}\ \isavar{a}\ \isactrlbold N{\isacharsemicolon}{\kern0pt}\ \isavar{{\isasymGamma}}\ {\isasymturnstile}\ \isavar{b}\ \isactrlbold N{\isasymrbrakk}\ {\isasymLongrightarrow}\ \isavar{{\isasymGamma}}\ {\isasymturnstile}\ \isavar{a}\ \isactrlbold {\isacharequal}{\kern0pt}\ \isavar{b}\ \isactrlbold B}%
}%
\SNIP{Hybrids-Paper-Statements:thm:ir-hyp+2-0}{%
\isakeywordONE{thm}\isamarkupfalse%
\ ir{\isacharunderscore}{\kern0pt}hyp%
\isanewline%
}%
\SNIP{Hybrids-Paper-Statements:thm:ir-hyp+2-1}{%
\isa{\isaconst{wft}\ \isavar{c}\ {\isasymLongrightarrow}\ \isavar{c}\ {\isasymtriangleright}\ \isavar{{\isasymGamma}}\ {\isasymturnstile}\ \isavar{c}}%
}%
\SNIP{Hybrids-Paper-Statements:thm:ir-impI-bool+2-0}{%
\isakeywordONE{thm}\isamarkupfalse%
\ ir{\isacharunderscore}{\kern0pt}impI{\isacharunderscore}{\kern0pt}bool%
\isanewline%
}%
\SNIP{Hybrids-Paper-Statements:thm:ir-impI-bool+2-1}{%
\isa{{\isasymlbrakk}\isavar{{\isasymGamma}}\ {\isasymturnstile}\ \isavar{a}\ \isactrlbold B{\isacharsemicolon}{\kern0pt}\ \isavar{a}\ {\isasymtriangleright}\ \isavar{{\isasymGamma}}\ {\isasymturnstile}\ \isavar{c}{\isasymrbrakk}\ {\isasymLongrightarrow}\ \isavar{{\isasymGamma}}\ {\isasymturnstile}\ \isavar{a}\ \isactrlbold {\isasymlongrightarrow}\ \isavar{c}}%
}%
\SNIP{Hybrids-Paper-Statements:thm:ir-impTI+2-0}{%
\isakeywordONE{thm}\isamarkupfalse%
\ ir{\isacharunderscore}{\kern0pt}impTI%
\isanewline%
}%
\SNIP{Hybrids-Paper-Statements:thm:ir-impTI+2-1}{%
\isa{{\isasymlbrakk}\isavar{{\isasymGamma}}\ {\isasymturnstile}\ \isavar{a}\ \isactrlbold B{\isacharsemicolon}{\kern0pt}\ \isavar{{\isasymGamma}}\ {\isasymturnstile}\ \isavar{b}\ \isactrlbold B{\isasymrbrakk}\ {\isasymLongrightarrow}\ \isavar{{\isasymGamma}}\ {\isasymturnstile}\ \isavar{a}\ \isactrlbold {\isasymlongrightarrow}\ \isavar{b}\ \isactrlbold B}%
}%
\SNIP{Hybrids-Paper-Statements:thm:ir-mp+2-0}{%
\isakeywordONE{thm}\isamarkupfalse%
\ ir{\isacharunderscore}{\kern0pt}mp%
\isanewline%
}%
\SNIP{Hybrids-Paper-Statements:thm:ir-mp+2-1}{%
\isa{{\isasymlbrakk}\isavar{{\isasymGamma}}\ {\isasymturnstile}\ \isavar{a}\ \isactrlbold {\isasymlongrightarrow}\ \isavar{c}{\isacharsemicolon}{\kern0pt}\ \isavar{{\isasymGamma}}\ {\isasymturnstile}\ \isavar{a}{\isacharsemicolon}{\kern0pt}\ \isaconst{wft}\ \isavar{c}{\isasymrbrakk}\ {\isasymLongrightarrow}\ \isavar{{\isasymGamma}}\ {\isasymturnstile}\ \isavar{c}}%
}%
\SNIP{Hybrids-Paper-Statements:thm:ir-negE+2-0}{%
\isakeywordONE{thm}\isamarkupfalse%
\ ir{\isacharunderscore}{\kern0pt}negE%
\isanewline%
}%
\SNIP{Hybrids-Paper-Statements:thm:ir-negE+2-1}{%
\isa{{\isasymlbrakk}\isavar{{\isasymGamma}}\ {\isasymturnstile}\ \isactrlbold {\isasymnot}\isavar{a}{\isacharsemicolon}{\kern0pt}\ \isavar{{\isasymGamma}}\ {\isasymturnstile}\ \isavar{a}{\isacharsemicolon}{\kern0pt}\ \isaconst{wft}\ \isavar{c}{\isasymrbrakk}\ {\isasymLongrightarrow}\ \isavar{{\isasymGamma}}\ {\isasymturnstile}\ \isavar{c}}%
}%
\SNIP{Hybrids-Paper-Statements:thm:ir-negTI+2-0}{%
\isakeywordONE{thm}\isamarkupfalse%
\ ir{\isacharunderscore}{\kern0pt}negTI%
\isanewline%
}%
\SNIP{Hybrids-Paper-Statements:thm:ir-negTI+2-1}{%
\isa{\isavar{{\isasymGamma}}\ {\isasymturnstile}\ \isavar{a}\ \isactrlbold B\ {\isasymLongrightarrow}\ \isavar{{\isasymGamma}}\ {\isasymturnstile}\ \isactrlbold {\isasymnot}\isavar{a}\ \isactrlbold B}%
}%
\SNIP{Hybrids-Paper-Statements:thm:ir-not-allE+2-0}{%
\isakeywordONE{thm}\isamarkupfalse%
\ ir{\isacharunderscore}{\kern0pt}not{\isacharunderscore}{\kern0pt}allE%
\isanewline%
}%
\SNIP{Hybrids-Paper-Statements:thm:ir-not-allE+2-1}{%
\isa{{\isasymlbrakk}\isavar{{\isasymGamma}}\ {\isasymturnstile}\ \isactrlbold {\isasymnot}\isactrlbold A\ \isactrlbold {\isasymcdot}\ \isavar{f}{\isacharsemicolon}{\kern0pt}\ \isactrlbold v\isactrlsub {\isadigit{0}}\ \isactrlbold N\ {\isasymtriangleright}\ \isactrlbold {\isasymnot}{\isacharparenleft}{\kern0pt}{\isasymupharpoonleft}\isavar{f}{\isacharparenright}{\kern0pt}\ \isactrlbold {\isasymcdot}\ \isactrlbold v\isactrlsub {\isadigit{0}}\ {\isasymtriangleright}\ {\isasymupharpoonleft}\isavar{{\isasymGamma}}\ {\isasymturnstile}\ {\isasymupharpoonleft}\isavar{c}{\isasymrbrakk}\ {\isasymLongrightarrow}\ \isavar{{\isasymGamma}}\ {\isasymturnstile}\ \isavar{c}}%
}%
\SNIP{Hybrids-Paper-Statements:thm:ir-not-allI+2-0}{%
\isakeywordONE{thm}\isamarkupfalse%
\ ir{\isacharunderscore}{\kern0pt}not{\isacharunderscore}{\kern0pt}allI%
\isanewline%
}%
\SNIP{Hybrids-Paper-Statements:thm:ir-not-allI+2-1}{%
\isa{{\isasymlbrakk}\isavar{{\isasymGamma}}\ {\isasymturnstile}\ \isactrlbold {\isasymnot}\isavar{f}\ \isactrlbold {\isasymcdot}\ \isavar{a}{\isacharsemicolon}{\kern0pt}\ \isavar{{\isasymGamma}}\ {\isasymturnstile}\ \isavar{a}\ \isactrlbold N{\isasymrbrakk}\ {\isasymLongrightarrow}\ \isavar{{\isasymGamma}}\ {\isasymturnstile}\ \isactrlbold {\isasymnot}\isactrlbold A\ \isactrlbold {\isasymcdot}\ \isavar{f}}%
}%
\SNIP{Hybrids-Paper-Statements:thm:ir-orTI+2-0}{%
\isakeywordONE{thm}\isamarkupfalse%
\ ir{\isacharunderscore}{\kern0pt}orTI%
\isanewline%
}%
\SNIP{Hybrids-Paper-Statements:thm:ir-orTI+2-1}{%
\isa{{\isasymlbrakk}\isavar{{\isasymGamma}}\ {\isasymturnstile}\ \isavar{a}\ \isactrlbold B{\isacharsemicolon}{\kern0pt}\ \isavar{{\isasymGamma}}\ {\isasymturnstile}\ \isavar{b}\ \isactrlbold B{\isasymrbrakk}\ {\isasymLongrightarrow}\ \isavar{{\isasymGamma}}\ {\isasymturnstile}\ \isavar{a}\ \isactrlbold {\isasymor}\ \isavar{b}\ \isactrlbold B}%
}%
\SNIP{Hybrids-Paper-Statements:thm:ir-sub1+2-0}{%
\isakeywordONE{thm}\isamarkupfalse%
\ ir{\isacharunderscore}{\kern0pt}sub{\isadigit{1}}%
\isanewline%
}%
\SNIP{Hybrids-Paper-Statements:thm:ir-sub1+2-1}{%
\isa{{\isasymlbrakk}\isavar{{\isasymGamma}}\ {\isasymturnstile}\ \isavar{c}{\isacharsemicolon}{\kern0pt}\ \isaconst{wfc}\ \isavar{{\isasymGamma}}{\isacharsemicolon}{\kern0pt}\ \isaconst{wft}\ \isavar{s}{\isasymrbrakk}\ {\isasymLongrightarrow}\ {\isacharbrackleft}{\kern0pt}\isavar{v}{\isasymZpinj}\isavar{s}{\isacharbrackright}{\kern0pt}\isavar{{\isasymGamma}}\ {\isasymturnstile}\ {\isacharbrackleft}{\kern0pt}\isavar{v}{\isasymZpinj}\isavar{s}{\isacharbrackright}{\kern0pt}\isavar{c}}%
}%
\SNIP{Hybrids-Paper-Statements:thm:ir-subf+2-0}{%
\isakeywordONE{thm}\isamarkupfalse%
\ ir{\isacharunderscore}{\kern0pt}subf%
\isanewline%
}%
\SNIP{Hybrids-Paper-Statements:thm:ir-subf+2-1}{%
\isa{{\isasymlbrakk}\isavar{{\isasymGamma}}\ {\isasymturnstile}\ \isavar{c}{\isacharsemicolon}{\kern0pt}\ \isaconst{wfc}\ \isavar{{\isasymGamma}}{\isacharsemicolon}{\kern0pt}\ {\isasymAnd}\isabound{v}{\isachardot}{\kern0pt}\ \isaconst{wft}\ {\isacharparenleft}{\kern0pt}\isavar{{\isasymsigma}}\ \isabound{v}{\isacharparenright}{\kern0pt}{\isasymrbrakk}\ {\isasymLongrightarrow}\ {\isacharparenleft}{\kern0pt}{\isasymdownharpoonleft}{\isacharparenright}{\kern0pt}\ \isavar{{\isasymsigma}}\ {\isacharbar}{\kern0pt}{\isacharbackquote}{\kern0pt}{\isacharbar}{\kern0pt}\ \isavar{{\isasymGamma}}\ {\isasymturnstile}\ \isavar{{\isasymsigma}}\ {\isasymdownharpoonleft}\ \isavar{c}}%
}%
\SNIP{Hybrids-Paper-Statements:thm:ir-suc-ne0+2-0}{%
\isakeywordONE{thm}\isamarkupfalse%
\ ir{\isacharunderscore}{\kern0pt}suc{\isacharunderscore}{\kern0pt}ne{\isadigit{0}}%
\isanewline%
}%
\SNIP{Hybrids-Paper-Statements:thm:ir-suc-ne0+2-1}{%
\isa{\isavar{{\isasymGamma}}\ {\isasymturnstile}\ \isavar{a}\ \isactrlbold N\ {\isasymLongrightarrow}\ \isavar{{\isasymGamma}}\ {\isasymturnstile}\ \isactrlbold S\ \isavar{a}\ \isactrlbold {\isasymnoteq}\ \isactrlbold {\isadigit{0}}}%
}%
\SNIP{Hybrids-Paper-Statements:thm:ir-univE+1-0}{%
\isakeywordONE{thm}\isamarkupfalse%
\ ir{\isacharunderscore}{\kern0pt}univE%
\isanewline%
}%
\SNIP{Hybrids-Paper-Statements:thm:ir-univE+1-1}{%
\isa{{\isasymlbrakk}\isavar{{\isasymGamma}}\ {\isasymturnstile}\ \isactrlbold A\ \isactrlbold {\isasymcdot}\ {\isacharparenleft}{\kern0pt}\isactrlbold {\isasymlambda}\isavar{b}{\isacharparenright}{\kern0pt}{\isacharsemicolon}{\kern0pt}\ \isavar{{\isasymGamma}}\ {\isasymturnstile}\ \isavar{j}\ \isactrlbold N{\isasymrbrakk}\ {\isasymLongrightarrow}\ \isavar{{\isasymGamma}}\ {\isasymturnstile}\ \isaconst{bsub}\ \isavar{j}\ \isavar{b}}%
}%
\SNIP{Hybrids-Paper-Statements:thm:ir-weaken0+1-0}{%
\isakeywordONE{thm}\isamarkupfalse%
\ ir{\isacharunderscore}{\kern0pt}weaken{\isadigit{0}}%
\isanewline%
}%
\SNIP{Hybrids-Paper-Statements:thm:ir-weaken0+1-1}{%
\isa{{\isasymemptyset}\ {\isasymturnstile}\ \isavar{c}\ {\isasymLongrightarrow}\ \isavar{{\isasymGamma}}\ {\isasymturnstile}\ \isavar{c}}%
}%
\SNIP{Hybrids-Paper-Statements:thm:ir-weaken-sub+2-0}{%
\isakeywordONE{thm}\isamarkupfalse%
\ ir{\isacharunderscore}{\kern0pt}weaken{\isacharunderscore}{\kern0pt}sub%
\isanewline%
}%
\SNIP{Hybrids-Paper-Statements:thm:ir-weaken-sub+2-1}{%
\isa{{\isasymlbrakk}\isavar{{\isasymGamma}}\ {\isasymturnstile}\ \isavar{c}{\isacharsemicolon}{\kern0pt}\ \isavar{{\isasymGamma}}\ {\isacharbar}{\kern0pt}{\isasymsubseteq}{\isacharbar}{\kern0pt}\ \isavar{{\isasymDelta}}{\isasymrbrakk}\ {\isasymLongrightarrow}\ \isavar{{\isasymDelta}}\ {\isasymturnstile}\ \isavar{c}}%
}%
\SNIP{Hybrids-Paper-Statements:thm:rga-embed-0}{%
\isakeywordONE{thm}\isamarkupfalse%
\ rga{\isacharunderscore}{\kern0pt}embed%
\isanewline%
}%
\SNIP{Hybrids-Paper-Statements:thm:rga-embed-1}{%
\isa{\isaconst{prf{\isacharunderscore}{\kern0pt}derives{\isachardot}{\kern0pt}entails}\ \isaconst{rga{\isachardot}{\kern0pt}derives}\ \isavar{H}\ \isavar{c}\ {\isasymLongrightarrow}\ \isavar{H}\ {\isasymturnstile}\ \isavar{c}}%
}%
\SNIP{Hybrids-Paper-Statements:thm:rp-allI+1-0}{%
\isakeywordONE{thm}\isamarkupfalse%
\ rp{\isacharunderscore}{\kern0pt}allI%
\isanewline%
}%
\SNIP{Hybrids-Paper-Statements:thm:rp-allI+1-1}{%
\isa{{\isasymlbrakk}\isaconst{wfc}\ \isavar{{\isasymDelta}}{\isacharsemicolon}{\kern0pt}\ {\isasymAnd}\isabound{j}{\isachardot}{\kern0pt}\ {\isasymnot}\ \isaconst{free}\ \isabound{j}\ \isavar{{\isasymDelta}}\ {\isasymLongrightarrow}\ \isaconst{trmVar}\ \isabound{j}\ \isactrlbold N\ {\isasymtriangleright}\ \isavar{{\isasymDelta}}\ {\isasymturnstile}\ \isaconst{bsub}\ {\isacharparenleft}{\kern0pt}\isaconst{trmVar}\ \isabound{j}{\isacharparenright}{\kern0pt}\ \isavar{b}{\isasymrbrakk}\ {\isasymLongrightarrow}\ \isavar{{\isasymDelta}}\ {\isasymturnstile}\ \isactrlbold A\ \isactrlbold {\isasymcdot}\ {\isacharparenleft}{\kern0pt}\isactrlbold {\isasymlambda}\isavar{b}{\isacharparenright}{\kern0pt}}%
}%
\SNIP{Hybrids-Paper-Statements:thm:wpI-all+1-0}{%
\isakeywordONE{thm}\isamarkupfalse%
\ wpI{\isacharunderscore}{\kern0pt}all%
\isanewline%
}%
\SNIP{Hybrids-Paper-Statements:thm:wpI-all+1-1}{%
\isa{{\isasymlbrakk}\isaconst{wfc}\ \isavar{{\isasymGamma}}{\isacharsemicolon}{\kern0pt}\ {\isasymAnd}\isabound{{\isasymDelta}}\ \isabound{j}{\isachardot}{\kern0pt}\ {\isasymlbrakk}\isaconst{wfc}\ \isabound{{\isasymDelta}}{\isacharsemicolon}{\kern0pt}\ {\isasymAnd}\isabound{{\isasymphi}}{\isachardot}{\kern0pt}\ \isavar{{\isasymGamma}}\ {\isasymturnstile}\ \isabound{{\isasymphi}}\ {\isasymLongrightarrow}\ \isabound{{\isasymDelta}}\ {\isasymturnstile}\ \isabound{{\isasymphi}}{\isacharsemicolon}{\kern0pt}\ \isabound{{\isasymDelta}}\ {\isasymturnstile}\ \isabound{j}\ \isactrlbold N{\isasymrbrakk}\ {\isasymLongrightarrow}\ \isabound{{\isasymDelta}}\ {\isasymturnstile}\ \isaconst{bsub}\ \isabound{j}\ \isavar{b}{\isasymrbrakk}\ {\isasymLongrightarrow}\ \isavar{{\isasymGamma}}\ {\isasymturnstile}\ \isactrlbold A\ \isactrlbold {\isasymcdot}\ {\isacharparenleft}{\kern0pt}\isactrlbold {\isasymlambda}\isavar{b}{\isacharparenright}{\kern0pt}}%
}%
\SNIP{Hybrids-Paper-Statements:context:gz-adet-0}{%
\isakeywordONE{context}\isamarkupfalse%
\ gz{\isacharunderscore}{\kern0pt}adet%
}%
\SNIP{Hybrids-Paper-Statements:thm:ga-SL-0}{%
\isakeywordONE{thm}\isamarkupfalse%
\ ga{\isacharunderscore}{\kern0pt}SL%
\isanewline%
}%
\SNIP{Hybrids-Paper-Statements:thm:ga-SL-1}{%
\isa{{\isasymlbrakk}\isaconst{okV}\ \isavar{{\isasymsigma}}\ \isavar{{\isasymrho}{\isadigit{0}}{\isachardot}{\kern0pt}{\isadigit{0}}}\ \isavar{{\isasymrho}}{\isacharsemicolon}{\kern0pt}\ \isafree{Adm}\ {\isacharparenleft}{\kern0pt}{\isasymlambda}\isabound{{\isasymrho}}\ \isabound{t}\ \isabound{w}{\isachardot}{\kern0pt}\ \isafree{gzh}\ \isabound{{\isasymrho}}\ \isabound{t}\ \isabound{w}\ {\isasymand}\ {\isacharparenleft}{\kern0pt}{\isasymforall}\isabound{{\isasymsigma}}\ \isabound{{\isasymrho}{\isadigit{0}}}{\isachardot}{\kern0pt}\ \isaconst{okR}\ \isabound{{\isasymsigma}}\ \isabound{{\isasymrho}{\isadigit{0}}}\ \isabound{{\isasymrho}}\ {\isasymlongrightarrow}\ \isafree{gzh}\ \isabound{{\isasymrho}{\isadigit{0}}}\ {\isacharparenleft}{\kern0pt}\isabound{{\isasymsigma}}\ {\isasymdownharpoonleft}\ \isabound{t}{\isacharparenright}{\kern0pt}\ {\isacharparenleft}{\kern0pt}\isaconst{xsubf}\ \isabound{{\isasymsigma}}\ \isabound{w}{\isacharparenright}{\kern0pt}{\isacharparenright}{\kern0pt}{\isacharparenright}{\kern0pt}\ {\isacharparenleft}{\kern0pt}{\isasymlambda}\isabound{{\isasymrho}}\ \isabound{t}\ \isabound{r}{\isachardot}{\kern0pt}\ \isafree{gzv}\ \isabound{{\isasymrho}}\ \isabound{t}\ \isabound{r}\ {\isasymand}\ {\isacharparenleft}{\kern0pt}{\isasymforall}\isabound{{\isasymsigma}}\ \isabound{{\isasymrho}{\isadigit{0}}}{\isachardot}{\kern0pt}\ \isaconst{okR}\ \isabound{{\isasymsigma}}\ \isabound{{\isasymrho}{\isadigit{0}}}\ \isabound{{\isasymrho}}\ {\isasymlongrightarrow}\ \isafree{gzv}\ \isabound{{\isasymrho}{\isadigit{0}}}\ {\isacharparenleft}{\kern0pt}\isabound{{\isasymsigma}}\ {\isasymdownharpoonleft}\ \isabound{t}{\isacharparenright}{\kern0pt}\ \isabound{r}{\isacharparenright}{\kern0pt}{\isacharparenright}{\kern0pt}{\isacharsemicolon}{\kern0pt}\ \isafree{Adm}\ {\isacharparenleft}{\kern0pt}{\isasymlambda}\isabound{{\isasymrho}}\ \isabound{t}\ \isabound{w}{\isachardot}{\kern0pt}\ \isafree{gzh}\ \isabound{{\isasymrho}}\ \isabound{t}\ \isabound{w}\ {\isasymand}\ {\isacharparenleft}{\kern0pt}{\isasymforall}\isabound{{\isasymsigma}}\ \isabound{{\isasymrho}{\isadigit{0}}}{\isachardot}{\kern0pt}\ \isaconst{okV}\ \isabound{{\isasymsigma}}\ \isabound{{\isasymrho}{\isadigit{0}}}\ \isabound{{\isasymrho}}\ {\isasymlongrightarrow}\ \isafree{gzh}\ \isabound{{\isasymrho}{\isadigit{0}}}\ {\isacharparenleft}{\kern0pt}\isabound{{\isasymsigma}}\ {\isasymdownharpoonleft}\ \isabound{t}{\isacharparenright}{\kern0pt}\ {\isacharparenleft}{\kern0pt}\isaconst{xsubf}\ \isabound{{\isasymsigma}}\ \isabound{w}{\isacharparenright}{\kern0pt}{\isacharparenright}{\kern0pt}{\isacharparenright}{\kern0pt}\ {\isacharparenleft}{\kern0pt}{\isasymlambda}\isabound{{\isasymrho}}\ \isabound{t}\ \isabound{r}{\isachardot}{\kern0pt}\ \isafree{gzv}\ \isabound{{\isasymrho}}\ \isabound{t}\ \isabound{r}\ {\isasymand}\ {\isacharparenleft}{\kern0pt}{\isasymforall}\isabound{{\isasymsigma}}\ \isabound{{\isasymrho}{\isadigit{0}}}{\isachardot}{\kern0pt}\ \isaconst{okV}\ \isabound{{\isasymsigma}}\ \isabound{{\isasymrho}{\isadigit{0}}}\ \isabound{{\isasymrho}}\ {\isasymlongrightarrow}\ \isafree{gzv}\ \isabound{{\isasymrho}{\isadigit{0}}}\ {\isacharparenleft}{\kern0pt}\isabound{{\isasymsigma}}\ {\isasymdownharpoonleft}\ \isabound{t}{\isacharparenright}{\kern0pt}\ \isabound{r}{\isacharparenright}{\kern0pt}{\isacharparenright}{\kern0pt}{\isacharsemicolon}{\kern0pt}\ \isafree{Adm}\ {\isacharparenleft}{\kern0pt}{\isasymlambda}\isabound{{\isasymrho}}\ \isabound{t}\ \isabound{w}{\isachardot}{\kern0pt}\ \isafree{gzh}\ \isabound{{\isasymrho}}\ \isabound{t}\ \isabound{w}\ {\isasymand}\ \isaconst{slHn}\ \isabound{{\isasymrho}}\ \isabound{t}\ \isabound{w}{\isacharparenright}{\kern0pt}\ {\isacharparenleft}{\kern0pt}{\isasymlambda}\isabound{{\isasymrho}}\ \isabound{t}\ \isabound{r}{\isachardot}{\kern0pt}\ \isafree{gzv}\ \isabound{{\isasymrho}}\ \isabound{t}\ \isabound{r}\ {\isasymand}\ \isaconst{slVn}\ \isabound{{\isasymrho}}\ \isabound{t}\ \isabound{r}{\isacharparenright}{\kern0pt}{\isasymrbrakk}\ {\isasymLongrightarrow}\ \isafree{gzv}\ \isavar{{\isasymrho}{\isadigit{0}}{\isachardot}{\kern0pt}{\isadigit{0}}}\ {\isacharparenleft}{\kern0pt}\isavar{{\isasymsigma}}\ {\isasymdownharpoonleft}\ \isavar{t}{\isacharparenright}{\kern0pt}\ \isavar{r}\ {\isacharequal}{\kern0pt}\ \isafree{gzv}\ \isavar{{\isasymrho}}\ \isavar{t}\ \isavar{r}}%
}%
\SNIP{Hybrids-Paper-Statements:context:gz-alfp-0}{%
\isakeywordONE{context}\isamarkupfalse%
\ gz{\isacharunderscore}{\kern0pt}alfp%
}%
\SNIP{Hybrids-Paper-Statements:thm:ga-det-excl-0}{%
\isakeywordONE{thm}\isamarkupfalse%
\ ga{\isacharunderscore}{\kern0pt}det{\isacharunderscore}{\kern0pt}excl%
\isanewline%
}%
\SNIP{Hybrids-Paper-Statements:thm:ga-det-excl-1}{%
\isa{{\isasymlbrakk}\isafree{Adm}\ {\isacharparenleft}{\kern0pt}{\isasymlambda}\isabound{{\isasymrho}}\ \isabound{t}\ \isabound{w}{\isachardot}{\kern0pt}\ \isafree{gzh}\ \isabound{{\isasymrho}}\ \isabound{t}\ \isabound{w}\ {\isasymand}\ {\isacharparenleft}{\kern0pt}{\isasymforall}\isabound{w{\isacharprime}{\kern0pt}}{\isachardot}{\kern0pt}\ \isafree{gzh}\ \isabound{{\isasymrho}}\ \isabound{t}\ \isabound{w{\isacharprime}{\kern0pt}}\ {\isasymlongrightarrow}\ \isabound{w{\isacharprime}{\kern0pt}}\ {\isacharequal}{\kern0pt}\ \isabound{w}{\isacharparenright}{\kern0pt}\ {\isasymand}\ {\isacharparenleft}{\kern0pt}{\isasymforall}\isabound{r}{\isachardot}{\kern0pt}\ {\isasymnot}\ \isafree{gzv}\ \isabound{{\isasymrho}}\ \isabound{t}\ \isabound{r}{\isacharparenright}{\kern0pt}{\isacharparenright}{\kern0pt}\ {\isacharparenleft}{\kern0pt}{\isasymlambda}\isabound{{\isasymrho}}\ \isabound{t}\ \isabound{r}{\isachardot}{\kern0pt}\ \isafree{gzv}\ \isabound{{\isasymrho}}\ \isabound{t}\ \isabound{r}\ {\isasymand}\ {\isacharparenleft}{\kern0pt}{\isasymforall}\isabound{r{\isacharprime}{\kern0pt}}{\isachardot}{\kern0pt}\ \isafree{gzv}\ \isabound{{\isasymrho}}\ \isabound{t}\ \isabound{r{\isacharprime}{\kern0pt}}\ {\isasymlongrightarrow}\ \isabound{r{\isacharprime}{\kern0pt}}\ {\isacharequal}{\kern0pt}\ \isabound{r}{\isacharparenright}{\kern0pt}\ {\isasymand}\ {\isacharparenleft}{\kern0pt}{\isasymforall}\isabound{w}{\isachardot}{\kern0pt}\ {\isasymnot}\ \isafree{gzh}\ \isabound{{\isasymrho}}\ \isabound{t}\ \isabound{w}{\isacharparenright}{\kern0pt}{\isacharparenright}{\kern0pt}{\isacharsemicolon}{\kern0pt}\ \isafree{gzh}\ \isavar{{\isasymrho}}\ \isavar{t}\ \isavar{w}{\isasymrbrakk}\ {\isasymLongrightarrow}\ {\isacharparenleft}{\kern0pt}{\isasymforall}\isabound{w{\isacharprime}{\kern0pt}}{\isachardot}{\kern0pt}\ \isafree{gzh}\ \isavar{{\isasymrho}}\ \isavar{t}\ \isabound{w{\isacharprime}{\kern0pt}}\ {\isasymlongrightarrow}\ \isabound{w{\isacharprime}{\kern0pt}}\ {\isacharequal}{\kern0pt}\ \isavar{w}{\isacharparenright}{\kern0pt}\ {\isasymand}\ {\isacharparenleft}{\kern0pt}{\isasymforall}\isabound{r}{\isachardot}{\kern0pt}\ {\isasymnot}\ \isafree{gzv}\ \isavar{{\isasymrho}}\ \isavar{t}\ \isabound{r}{\isacharparenright}{\kern0pt}\isasep\isanewline%
}%
\SNIP{Hybrids-Paper-Statements:thm:ga-det-excl-2}{%
{\isasymlbrakk}\isafree{Adm}\ {\isacharparenleft}{\kern0pt}{\isasymlambda}\isabound{{\isasymrho}}\ \isabound{t}\ \isabound{w}{\isachardot}{\kern0pt}\ \isafree{gzh}\ \isabound{{\isasymrho}}\ \isabound{t}\ \isabound{w}\ {\isasymand}\ {\isacharparenleft}{\kern0pt}{\isasymforall}\isabound{w{\isacharprime}{\kern0pt}}{\isachardot}{\kern0pt}\ \isafree{gzh}\ \isabound{{\isasymrho}}\ \isabound{t}\ \isabound{w{\isacharprime}{\kern0pt}}\ {\isasymlongrightarrow}\ \isabound{w{\isacharprime}{\kern0pt}}\ {\isacharequal}{\kern0pt}\ \isabound{w}{\isacharparenright}{\kern0pt}\ {\isasymand}\ {\isacharparenleft}{\kern0pt}{\isasymforall}\isabound{r}{\isachardot}{\kern0pt}\ {\isasymnot}\ \isafree{gzv}\ \isabound{{\isasymrho}}\ \isabound{t}\ \isabound{r}{\isacharparenright}{\kern0pt}{\isacharparenright}{\kern0pt}\ {\isacharparenleft}{\kern0pt}{\isasymlambda}\isabound{{\isasymrho}}\ \isabound{t}\ \isabound{r}{\isachardot}{\kern0pt}\ \isafree{gzv}\ \isabound{{\isasymrho}}\ \isabound{t}\ \isabound{r}\ {\isasymand}\ {\isacharparenleft}{\kern0pt}{\isasymforall}\isabound{r{\isacharprime}{\kern0pt}}{\isachardot}{\kern0pt}\ \isafree{gzv}\ \isabound{{\isasymrho}}\ \isabound{t}\ \isabound{r{\isacharprime}{\kern0pt}}\ {\isasymlongrightarrow}\ \isabound{r{\isacharprime}{\kern0pt}}\ {\isacharequal}{\kern0pt}\ \isabound{r}{\isacharparenright}{\kern0pt}\ {\isasymand}\ {\isacharparenleft}{\kern0pt}{\isasymforall}\isabound{w}{\isachardot}{\kern0pt}\ {\isasymnot}\ \isafree{gzh}\ \isabound{{\isasymrho}}\ \isabound{t}\ \isabound{w}{\isacharparenright}{\kern0pt}{\isacharparenright}{\kern0pt}{\isacharsemicolon}{\kern0pt}\ \isafree{gzv}\ \isavar{{\isasymrho}}\ \isavar{t}\ \isavar{r}{\isasymrbrakk}\ {\isasymLongrightarrow}\ {\isacharparenleft}{\kern0pt}{\isasymforall}\isabound{r{\isacharprime}{\kern0pt}}{\isachardot}{\kern0pt}\ \isafree{gzv}\ \isavar{{\isasymrho}}\ \isavar{t}\ \isabound{r{\isacharprime}{\kern0pt}}\ {\isasymlongrightarrow}\ \isabound{r{\isacharprime}{\kern0pt}}\ {\isacharequal}{\kern0pt}\ \isavar{r}{\isacharparenright}{\kern0pt}\ {\isasymand}\ {\isacharparenleft}{\kern0pt}{\isasymforall}\isabound{w}{\isachardot}{\kern0pt}\ {\isasymnot}\ \isafree{gzh}\ \isavar{{\isasymrho}}\ \isavar{t}\ \isabound{w}{\isacharparenright}{\kern0pt}}%
}%
\SNIP{Hybrids-Paper-Statements:context:gsem+1-0}{%
\isakeywordONE{context}\isamarkupfalse%
\ gsem%
}%
\SNIP{Hybrids-Paper-Statements:thm:gfix-gwosr-ind-par-0}{%
\isakeywordONE{thm}\isamarkupfalse%
\ gfix{\isacharunderscore}{\kern0pt}gwosr{\isacharunderscore}{\kern0pt}ind{\isacharunderscore}{\kern0pt}par%
\isanewline%
}%
\SNIP{Hybrids-Paper-Statements:thm:gfix-gwosr-ind-par-1}{%
\isa{{\isasymlbrakk}\isaconst{posP}\ {\isadigit{1}}\ \isavar{{\isasymPhi}}{\isacharsemicolon}{\kern0pt}\ \isaconst{wft}\ \isavar{{\isasymPhi}}{\isacharsemicolon}{\kern0pt}\ \isaconst{wft}\ \isavar{P}{\isacharsemicolon}{\kern0pt}\ {\isasymAnd}\isabound{{\isasymDelta}}\ \isabound{v}{\isachardot}{\kern0pt}\ {\isasymlbrakk}\isaconst{wfc}\ \isabound{{\isasymDelta}}{\isacharsemicolon}{\kern0pt}\ \isaconst{wft}\ \isabound{v}{\isacharsemicolon}{\kern0pt}\ \isabound{{\isasymDelta}}\ {\isasymturnstile}\ \isabound{v}\ \isactrlbold N{\isacharsemicolon}{\kern0pt}\ \isabound{{\isasymDelta}}\ {\isasymturnstile}\ \isaconst{trmGfix}\ \isavar{{\isasymPhi}}\ \isactrlbold {\isasymcdot}\ \isabound{v}{\isasymrbrakk}\ {\isasymLongrightarrow}\ \isabound{{\isasymDelta}}\ {\isasymturnstile}\ \isavar{P}\ \isactrlbold {\isasymcdot}\ \isabound{v}{\isacharsemicolon}{\kern0pt}\ {\isasymAnd}\isabound{{\isasymDelta}}\ \isabound{v}{\isachardot}{\kern0pt}\ {\isasymlbrakk}\isaconst{wfc}\ \isabound{{\isasymDelta}}{\isacharsemicolon}{\kern0pt}\ \isaconst{wft}\ \isabound{v}{\isacharsemicolon}{\kern0pt}\ \isabound{{\isasymDelta}}\ {\isasymturnstile}\ \isabound{v}\ \isactrlbold N{\isacharsemicolon}{\kern0pt}\ \isabound{{\isasymDelta}}\ {\isasymturnstile}\ {\isacharparenleft}{\kern0pt}{\isasymupharpoonleft}\isaconst{trmGfix}\ \isavar{{\isasymPhi}}{\isacharparenright}{\kern0pt}\ \isactrlbold {\isasymcdot}\ \isabound{v}{\isasymrbrakk}\ {\isasymLongrightarrow}\ \isabound{{\isasymDelta}}\ {\isasymturnstile}\ {\isacharparenleft}{\kern0pt}{\isasymupharpoonleft}\isavar{P}{\isacharparenright}{\kern0pt}\ \isactrlbold {\isasymcdot}\ \isabound{v}{\isacharsemicolon}{\kern0pt}\ {\isasymAnd}\isabound{n}{\isachardot}{\kern0pt}\ {\isasymexists}\isabound{s}{\isachardot}{\kern0pt}\ \isaconst{gwosr}\ \isabound{s}\ {\isacharparenleft}{\kern0pt}\isaconst{gsub}\ \isavar{P}\ {\isacharparenleft}{\kern0pt}\isactrlbold n\isabound{n}{\isacharparenright}{\kern0pt}\ \isavar{{\isasymPhi}}{\isacharparenright}{\kern0pt}\ {\isasymlbrace}\isaconst{True}{\isasymrbrace}\ {\isasymLongrightarrow}\ {\isasymexists}\isabound{s}{\isachardot}{\kern0pt}\ \isaconst{gwosr}\ \isabound{s}\ {\isacharparenleft}{\kern0pt}\isavar{P}\ \isactrlbold {\isasymcdot}\ {\isacharparenleft}{\kern0pt}\isactrlbold n\isabound{n}{\isacharparenright}{\kern0pt}{\isacharparenright}{\kern0pt}\ {\isasymlbrace}\isaconst{True}{\isasymrbrace}{\isacharsemicolon}{\kern0pt}\ \isaconst{gwosr}\ \isavar{s}\ {\isacharparenleft}{\kern0pt}\isaconst{trmGfix}\ \isavar{{\isasymPhi}}\ \isactrlbold {\isasymcdot}\ {\isacharparenleft}{\kern0pt}\isactrlbold n\isavar{n}{\isacharparenright}{\kern0pt}{\isacharparenright}{\kern0pt}\ {\isasymlbrace}\isaconst{True}{\isasymrbrace}{\isasymrbrakk}\ {\isasymLongrightarrow}\ {\isasymexists}\isabound{s{\isacharprime}{\kern0pt}}{\isachardot}{\kern0pt}\ \isaconst{gwosr}\ \isabound{s{\isacharprime}{\kern0pt}}\ {\isacharparenleft}{\kern0pt}\isavar{P}\ \isactrlbold {\isasymcdot}\ {\isacharparenleft}{\kern0pt}\isactrlbold n\isavar{n}{\isacharparenright}{\kern0pt}{\isacharparenright}{\kern0pt}\ {\isasymlbrace}\isaconst{True}{\isasymrbrace}}%
}%
\SNIP{Hybrids-Paper-Statements:thm:gs-complete-open-0}{%
\isakeywordONE{thm}\isamarkupfalse%
\ gs{\isacharunderscore}{\kern0pt}complete{\isacharunderscore}{\kern0pt}open%
\isanewline%
}%
\SNIP{Hybrids-Paper-Statements:thm:gs-complete-open-1}{%
\isa{{\isasymlbrakk}\isaconst{wft}\ \isavar{c}{\isacharsemicolon}{\kern0pt}\ \isaconst{gwosr}\ \isavar{s}\ \isavar{c}\ {\isasymlbrace}\isaconst{True}{\isasymrbrace}{\isasymrbrakk}\ {\isasymLongrightarrow}\ {\isasymemptyset}\ {\isasymturnstile}\ \isavar{c}}%
}%
\SNIP{Hybrids-Paper-Statements:thm:gwhev-A-0}{%
\isakeywordONE{thm}\isamarkupfalse%
\ gwhev{\isacharunderscore}{\kern0pt}A%
\isanewline%
}%
\SNIP{Hybrids-Paper-Statements:thm:gwhev-A-1}{%
\isa{\isaconst{gwhev}\ {\isacharparenleft}{\kern0pt}\isaconst{Suc}\ \isavar{s}{\isacharparenright}{\kern0pt}\ \isactrlbold A\ \isaconst{rhA}}%
}%
\SNIP{Hybrids-Paper-Statements:thm:gwhev-gwosr-step-mono-0}{%
\isakeywordONE{thm}\isamarkupfalse%
\ gwhev{\isacharunderscore}{\kern0pt}gwosr{\isacharunderscore}{\kern0pt}step{\isacharunderscore}{\kern0pt}mono%
\isanewline%
}%
\SNIP{Hybrids-Paper-Statements:thm:gwhev-gwosr-step-mono-1}{%
\isa{{\isasymlbrakk}\isaconst{gsem}\ \isavar{S{\isadigit{1}}{\isachardot}{\kern0pt}{\isadigit{0}}}{\isacharsemicolon}{\kern0pt}\ {\isasymAnd}\isabound{P}\ \isabound{{\isasymGamma}}\ \isabound{c}{\isachardot}{\kern0pt}\ \isafree{S}\ \isabound{P}\ \isabound{{\isasymGamma}}\ \isabound{c}\ {\isasymLongrightarrow}\ \isavar{S{\isadigit{1}}{\isachardot}{\kern0pt}{\isadigit{0}}}\ \isabound{P}\ \isabound{{\isasymGamma}}\ \isabound{c}{\isacharsemicolon}{\kern0pt}\ \isaconst{gwhev}\ \isavar{s}\ \isavar{t}\ \isavar{w}{\isasymrbrakk}\ {\isasymLongrightarrow}\ \isaconst{gsem{\isachardot}{\kern0pt}gwhev}\ \isavar{S{\isadigit{1}}{\isachardot}{\kern0pt}{\isadigit{0}}}\ \isavar{s}\ \isavar{t}\ \isavar{w}\isasep\isanewline%
}%
\SNIP{Hybrids-Paper-Statements:thm:gwhev-gwosr-step-mono-2}{%
{\isasymlbrakk}\isaconst{gsem}\ \isavar{S{\isadigit{1}}{\isachardot}{\kern0pt}{\isadigit{0}}}{\isacharsemicolon}{\kern0pt}\ {\isasymAnd}\isabound{P}\ \isabound{{\isasymGamma}}\ \isabound{c}{\isachardot}{\kern0pt}\ \isafree{S}\ \isabound{P}\ \isabound{{\isasymGamma}}\ \isabound{c}\ {\isasymLongrightarrow}\ \isavar{S{\isadigit{1}}{\isachardot}{\kern0pt}{\isadigit{0}}}\ \isabound{P}\ \isabound{{\isasymGamma}}\ \isabound{c}{\isacharsemicolon}{\kern0pt}\ \isaconst{gwosr}\ \isavar{s}\ \isavar{t}\ \isavar{r}{\isasymrbrakk}\ {\isasymLongrightarrow}\ \isaconst{gsem{\isachardot}{\kern0pt}gwosr}\ \isavar{S{\isadigit{1}}{\isachardot}{\kern0pt}{\isadigit{0}}}\ \isavar{s}\ \isavar{t}\ \isavar{r}}%
}%
\SNIP{Hybrids-Paper-Statements:thm:gwosr-Aapp-inv-0}{%
\isakeywordONE{thm}\isamarkupfalse%
\ gwosr{\isacharunderscore}{\kern0pt}Aapp{\isacharunderscore}{\kern0pt}inv%
\isanewline%
}%
\SNIP{Hybrids-Paper-Statements:thm:gwosr-Aapp-inv-1}{%
\isa{{\isasymlbrakk}\isaconst{gwosr}\ \isavar{s}\ {\isacharparenleft}{\kern0pt}\isactrlbold A\ \isactrlbold {\isasymcdot}\ \isavar{u}{\isacharparenright}{\kern0pt}\ \isavar{r}{\isacharsemicolon}{\kern0pt}\ {\isasymAnd}\isabound{s{\isacharprime}{\kern0pt}}\ \isabound{P}{\isachardot}{\kern0pt}\ {\isasymlbrakk}{\isasymlbrace}\isabound{P}{\isasymrbrace}\ {\isasymle}\ \isabound{s{\isacharprime}{\kern0pt}}{\isacharsemicolon}{\kern0pt}\ \isabound{P}\ {\isasymP}{\isasymlbrakk}{\isacharbraceleft}{\kern0pt}{\isacharbar}{\kern0pt}\isactrlbold v\isactrlsub {\isadigit{0}}\ \isactrlbold N{\isacharbar}{\kern0pt}{\isacharbraceright}{\kern0pt}\ {\isasymturnstile}\ {\isacharparenleft}{\kern0pt}{\isasymupharpoonleft}\isavar{u}{\isacharparenright}{\kern0pt}\ \isactrlbold {\isasymcdot}\ \isactrlbold v\isactrlsub {\isadigit{0}}{\isasymrbrakk}{\isacharsemicolon}{\kern0pt}\ {\isasymforall}\isabound{n}{\isachardot}{\kern0pt}\ {\isasymexists}\isabound{sn}{\isachardot}{\kern0pt}\ \isaconst{gwosr}\ \isabound{sn}\ {\isacharparenleft}{\kern0pt}\isavar{u}\ \isactrlbold {\isasymcdot}\ {\isacharparenleft}{\kern0pt}\isactrlbold n\isabound{n}{\isacharparenright}{\kern0pt}{\isacharparenright}{\kern0pt}\ {\isasymlbrace}\isaconst{True}{\isasymrbrace}{\isacharsemicolon}{\kern0pt}\ \isavar{r}\ {\isacharequal}{\kern0pt}\ {\isasymlbrace}\isaconst{True}{\isasymrbrace}{\isasymrbrakk}\ {\isasymLongrightarrow}\ \isavar{thesis}{\isacharsemicolon}{\kern0pt}\ {\isasymAnd}\isabound{i}\ \isabound{P}\ \isabound{si}{\isachardot}{\kern0pt}\ {\isasymlbrakk}\isabound{P}\ {\isasymP}{\isasymlbrakk}{\isasymemptyset}\ {\isasymturnstile}\ \isactrlbold {\isasymnot}\isavar{u}\ \isactrlbold {\isasymcdot}\ {\isacharparenleft}{\kern0pt}\isactrlbold n\isabound{i}{\isacharparenright}{\kern0pt}{\isasymrbrakk}{\isacharsemicolon}{\kern0pt}\ \isaconst{gwosr}\ \isabound{si}\ {\isacharparenleft}{\kern0pt}\isavar{u}\ \isactrlbold {\isasymcdot}\ {\isacharparenleft}{\kern0pt}\isactrlbold n\isabound{i}{\isacharparenright}{\kern0pt}{\isacharparenright}{\kern0pt}\ {\isasymlbrace}\isaconst{False}{\isasymrbrace}{\isacharsemicolon}{\kern0pt}\ \isavar{r}\ {\isacharequal}{\kern0pt}\ {\isasymlbrace}\isaconst{False}{\isasymrbrace}{\isasymrbrakk}\ {\isasymLongrightarrow}\ \isavar{thesis}{\isasymrbrakk}\ {\isasymLongrightarrow}\ \isavar{thesis}}%
}%
\SNIP{Hybrids-Paper-Statements:thm:gwosr-allT-0}{%
\isakeywordONE{thm}\isamarkupfalse%
\ gwosr{\isacharunderscore}{\kern0pt}allT%
\isanewline%
}%
\SNIP{Hybrids-Paper-Statements:thm:gwosr-allT-1}{%
\isa{{\isasymlbrakk}\isaconst{gwhev}\ \isavar{s}\ \isavar{t}\ \isaconst{rhA}{\isacharsemicolon}{\kern0pt}\ {\isasymlbrace}\isavar{P}{\isasymrbrace}\ {\isasymle}\ \isavar{s}{\isacharsemicolon}{\kern0pt}\ \isavar{P}\ {\isasymP}{\isasymlbrakk}{\isacharbraceleft}{\kern0pt}{\isacharbar}{\kern0pt}\isactrlbold v\isactrlsub {\isadigit{0}}\ \isactrlbold N{\isacharbar}{\kern0pt}{\isacharbraceright}{\kern0pt}\ {\isasymturnstile}\ {\isacharparenleft}{\kern0pt}{\isasymupharpoonleft}\isavar{u}{\isacharparenright}{\kern0pt}\ \isactrlbold {\isasymcdot}\ \isactrlbold v\isactrlsub {\isadigit{0}}{\isasymrbrakk}{\isacharsemicolon}{\kern0pt}\ {\isasymforall}\isabound{n}{\isachardot}{\kern0pt}\ {\isasymexists}\isabound{sn}{\isachardot}{\kern0pt}\ \isaconst{gwosr}\ \isabound{sn}\ {\isacharparenleft}{\kern0pt}\isavar{u}\ \isactrlbold {\isasymcdot}\ {\isacharparenleft}{\kern0pt}\isactrlbold n\isabound{n}{\isacharparenright}{\kern0pt}{\isacharparenright}{\kern0pt}\ {\isasymlbrace}\isaconst{True}{\isasymrbrace}{\isasymrbrakk}\ {\isasymLongrightarrow}\ \isaconst{gwosr}\ {\isacharparenleft}{\kern0pt}\isaconst{Suc}\ \isavar{s}{\isacharparenright}{\kern0pt}\ {\isacharparenleft}{\kern0pt}\isavar{t}\ \isactrlbold {\isasymcdot}\ \isavar{u}{\isacharparenright}{\kern0pt}\ {\isasymlbrace}\isaconst{True}{\isasymrbrace}}%
}%
\SNIP{Hybrids-Paper-Statements:thm:gwosr-omv-0}{%
\isakeywordONE{thm}\isamarkupfalse%
\ gwosr{\isacharunderscore}{\kern0pt}omv%
\isanewline%
}%
\SNIP{Hybrids-Paper-Statements:thm:gwosr-omv-1}{%
\isa{\isaconst{gwosr}\ \isavar{s}\ \isavar{t}\ \isavar{r}\ {\isasymLongrightarrow}\ \isaconst{omv}\ \isavar{t}\ \isavar{r}}%
}%
\SNIP{Hybrids-Paper-Statements:context:gcalc-sig+1-0}{%
\isakeywordONE{context}\isamarkupfalse%
\ gcalc{\isacharunderscore}{\kern0pt}sig%
}%
\SNIP{Hybrids-Paper-Statements:thm:gfold-absurd-0}{%
\isakeywordONE{thm}\isamarkupfalse%
\ gfold{\isacharunderscore}{\kern0pt}absurd%
\isanewline%
}%
\SNIP{Hybrids-Paper-Statements:thm:gfold-absurd-1}{%
\isa{{\isasymlbrakk}\isavar{{\isasymGamma}}\ {\isasymturnstile}\ \isactrlbold S\ \isactrlbold {\isadigit{0}}\ \isactrlbold {\isacharequal}{\kern0pt}\ \isactrlbold {\isadigit{0}}{\isacharsemicolon}{\kern0pt}\ \isafree{W}\ \isavar{c}{\isasymrbrakk}\ {\isasymLongrightarrow}\ \isavar{{\isasymGamma}}\ {\isasymturnstile}\ \isavar{c}}%
}%
\SNIP{Hybrids-Paper-Statements:thm:gfold-nest-snd-0}{%
\isakeywordONE{thm}\isamarkupfalse%
\ gfold{\isacharunderscore}{\kern0pt}nest{\isacharunderscore}{\kern0pt}snd%
\isanewline%
}%
\SNIP{Hybrids-Paper-Statements:thm:gfold-nest-snd-1}{%
\isa{{\isasymlbrakk}\isafree{W}\ \isavar{NT}{\isacharsemicolon}{\kern0pt}\ {\isasymAnd}\isabound{E}{\isachardot}{\kern0pt}\ \isabound{E}\ {\isasymin}\ \isaconst{set}\ \isavar{Es}\ {\isasymLongrightarrow}\ \isaconst{gfold{\isacharunderscore}{\kern0pt}snd}\ \isavar{Gk}\ \isavar{NT}\ \isavar{Dt}\ \isabound{E}{\isasymrbrakk}\ {\isasymLongrightarrow}\ \isaconst{gfold{\isacharunderscore}{\kern0pt}snd}\ \isavar{Gk}\ \isavar{NT}\ \isavar{Dt}\ {\isacharparenleft}{\kern0pt}\isaconst{rga{\isachardot}{\kern0pt}orNestIdx}\ \isavar{Es}{\isacharparenright}{\kern0pt}}%
}%
\SNIP{Hybrids-Paper-Statements:thm:gfold-snd-and-0}{%
\isakeywordONE{thm}\isamarkupfalse%
\ gfold{\isacharunderscore}{\kern0pt}snd{\isacharunderscore}{\kern0pt}and%
\isanewline%
}%
\SNIP{Hybrids-Paper-Statements:thm:gfold-snd-and-1}{%
\isa{\isaconst{gfold{\isacharunderscore}{\kern0pt}snd}\ \isavar{Gk}\ \isavar{NT}\ \isavar{Dt}\ \isavar{E}\ {\isasymLongrightarrow}\ \isaconst{gfold{\isacharunderscore}{\kern0pt}snd}\ \isavar{Gk}\ \isavar{NT}\ \isavar{Dt}\ {\isacharparenleft}{\kern0pt}\isaconst{rga{\isachardot}{\kern0pt}andIdx}\ \isavar{E}\ \isavar{G}{\isacharparenright}{\kern0pt}}%
}%
\SNIP{Hybrids-Paper-Statements:thm:gfold-snd-cite1c-and-0}{%
\isakeywordONE{thm}\isamarkupfalse%
\ gfold{\isacharunderscore}{\kern0pt}snd{\isacharunderscore}{\kern0pt}cite{\isadigit{1}}c{\isacharunderscore}{\kern0pt}and%
\isanewline%
}%
\SNIP{Hybrids-Paper-Statements:thm:gfold-snd-cite1c-and-1}{%
\isa{\isaconst{gfold{\isacharunderscore}{\kern0pt}snd}\ \isavar{Gk}\ \isavar{NT}\ \isavar{Dt}\ {\isacharparenleft}{\kern0pt}\isaconst{rga{\isachardot}{\kern0pt}cite{\isadigit{1}}cIdx}\ \isavar{P}{\isacharparenright}{\kern0pt}\ {\isasymLongrightarrow}\ \isaconst{gfold{\isacharunderscore}{\kern0pt}snd}\ \isavar{Gk}\ \isavar{NT}\ \isavar{Dt}\ {\isacharparenleft}{\kern0pt}\isaconst{rga{\isachardot}{\kern0pt}cite{\isadigit{1}}cIdx}\ {\isacharparenleft}{\kern0pt}\isaconst{rga{\isachardot}{\kern0pt}andIdx}\ \isavar{P}\ \isavar{G}{\isacharparenright}{\kern0pt}{\isacharparenright}{\kern0pt}}%
}%
\SNIP{Hybrids-Paper-Statements:thm:gfold-snd-cite2c-and-0}{%
\isakeywordONE{thm}\isamarkupfalse%
\ gfold{\isacharunderscore}{\kern0pt}snd{\isacharunderscore}{\kern0pt}cite{\isadigit{2}}c{\isacharunderscore}{\kern0pt}and%
\isanewline%
}%
\SNIP{Hybrids-Paper-Statements:thm:gfold-snd-cite2c-and-1}{%
\isa{\isaconst{gfold{\isacharunderscore}{\kern0pt}snd}\ \isavar{Gk}\ \isavar{NT}\ \isavar{Dt}\ {\isacharparenleft}{\kern0pt}\isaconst{rga{\isachardot}{\kern0pt}cite{\isadigit{2}}cIdx}\ \isavar{P}{\isacharparenright}{\kern0pt}\ {\isasymLongrightarrow}\ \isaconst{gfold{\isacharunderscore}{\kern0pt}snd}\ \isavar{Gk}\ \isavar{NT}\ \isavar{Dt}\ {\isacharparenleft}{\kern0pt}\isaconst{rga{\isachardot}{\kern0pt}cite{\isadigit{2}}cIdx}\ {\isacharparenleft}{\kern0pt}\isaconst{rga{\isachardot}{\kern0pt}andIdx}\ \isavar{P}\ \isavar{G}{\isacharparenright}{\kern0pt}{\isacharparenright}{\kern0pt}}%
}%
\SNIP{Hybrids-Paper-Statements:thm:gfold-snd-cite3c-and-0}{%
\isakeywordONE{thm}\isamarkupfalse%
\ gfold{\isacharunderscore}{\kern0pt}snd{\isacharunderscore}{\kern0pt}cite{\isadigit{3}}c{\isacharunderscore}{\kern0pt}and%
\isanewline%
}%
\SNIP{Hybrids-Paper-Statements:thm:gfold-snd-cite3c-and-1}{%
\isa{\isaconst{gfold{\isacharunderscore}{\kern0pt}snd}\ \isavar{Gk}\ \isavar{NT}\ \isavar{Dt}\ {\isacharparenleft}{\kern0pt}\isaconst{rga{\isachardot}{\kern0pt}cite{\isadigit{3}}cIdx}\ \isavar{P}{\isacharparenright}{\kern0pt}\ {\isasymLongrightarrow}\ \isaconst{gfold{\isacharunderscore}{\kern0pt}snd}\ \isavar{Gk}\ \isavar{NT}\ \isavar{Dt}\ {\isacharparenleft}{\kern0pt}\isaconst{rga{\isachardot}{\kern0pt}cite{\isadigit{3}}cIdx}\ {\isacharparenleft}{\kern0pt}\isaconst{rga{\isachardot}{\kern0pt}andIdx}\ \isavar{P}\ \isavar{G}{\isacharparenright}{\kern0pt}{\isacharparenright}{\kern0pt}}%
}%
\SNIP{Hybrids-Paper-Statements:thm:gfold-tp-0}{%
\isakeywordONE{thm}\isamarkupfalse%
\ gfold{\isacharunderscore}{\kern0pt}tp%
\isanewline%
}%
\SNIP{Hybrids-Paper-Statements:thm:gfold-tp-1}{%
\isa{{\isasymlbrakk}\isafree{W}\ \isavar{f}{\isacharsemicolon}{\kern0pt}\ \isavar{{\isasymGamma}}\ {\isasymturnstile}\ \isavar{a}\ \isactrlbold {\isacharequal}{\kern0pt}\ \isavar{b}{\isacharsemicolon}{\kern0pt}\ \isavar{{\isasymGamma}}\ {\isasymturnstile}\ \isavar{f}\ \isactrlbold {\isasymcdot}\ \isavar{a}{\isasymrbrakk}\ {\isasymLongrightarrow}\ \isavar{{\isasymGamma}}\ {\isasymturnstile}\ \isavar{f}\ \isactrlbold {\isasymcdot}\ \isavar{b}}%
}%
\SNIP{Hybrids-Paper-Statements:thm:gfold-via3-0}{%
\isakeywordONE{thm}\isamarkupfalse%
\ gfold{\isacharunderscore}{\kern0pt}via{\isadigit{3}}%
\isanewline%
}%
\SNIP{Hybrids-Paper-Statements:thm:gfold-via3-1}{%
\isa{{\isasymlbrakk}{\isasymAnd}\isabound{{\isasymDelta}}{\isachardot}{\kern0pt}\ {\isasymlbrakk}\isaconst{prf{\isacharunderscore}{\kern0pt}derives{\isachardot}{\kern0pt}entails}\ \isaconst{rga{\isachardot}{\kern0pt}derives}\ \isabound{{\isasymDelta}}\ \isavar{a}{\isacharsemicolon}{\kern0pt}\ \isaconst{prf{\isacharunderscore}{\kern0pt}derives{\isachardot}{\kern0pt}entails}\ \isaconst{rga{\isachardot}{\kern0pt}derives}\ \isabound{{\isasymDelta}}\ \isavar{b}{\isacharsemicolon}{\kern0pt}\ \isaconst{prf{\isacharunderscore}{\kern0pt}derives{\isachardot}{\kern0pt}entails}\ \isaconst{rga{\isachardot}{\kern0pt}derives}\ \isabound{{\isasymDelta}}\ \isavar{d}{\isasymrbrakk}\ {\isasymLongrightarrow}\ \isaconst{prf{\isacharunderscore}{\kern0pt}derives{\isachardot}{\kern0pt}entails}\ \isaconst{rga{\isachardot}{\kern0pt}derives}\ \isabound{{\isasymDelta}}\ \isavar{c}{\isacharsemicolon}{\kern0pt}\ \isavar{{\isasymGamma}}\ {\isasymturnstile}\ \isavar{a}{\isacharsemicolon}{\kern0pt}\ \isavar{{\isasymGamma}}\ {\isasymturnstile}\ \isavar{b}{\isacharsemicolon}{\kern0pt}\ \isavar{{\isasymGamma}}\ {\isasymturnstile}\ \isavar{d}{\isacharsemicolon}{\kern0pt}\ \isaconst{wft}\ \isavar{a}{\isacharsemicolon}{\kern0pt}\ \isaconst{wft}\ \isavar{b}{\isacharsemicolon}{\kern0pt}\ \isaconst{wft}\ \isavar{d}{\isasymrbrakk}\ {\isasymLongrightarrow}\ \isavar{{\isasymGamma}}\ {\isasymturnstile}\ \isavar{c}}%
}%
\SNIP{Hybrids-Paper-Statements:thm:gtg-sh-gcalc-sig-0}{%
\isakeywordONE{thm}\isamarkupfalse%
\ gtg{\isacharunderscore}{\kern0pt}sh{\isacharunderscore}{\kern0pt}gcalc{\isacharunderscore}{\kern0pt}sig%
\isanewline%
}%
\SNIP{Hybrids-Paper-Statements:thm:gtg-sh-gcalc-sig-1}{%
\isa{\isaconst{gtg{\isacharunderscore}{\kern0pt}cl}\ \isafree{W}\ \isavar{Ax}\ {\isasymLongrightarrow}\ \isaconst{gcalc{\isacharunderscore}{\kern0pt}sig}\ \isafree{W}\ \isafree{HS}\ {\isacharparenleft}{\kern0pt}\isaconst{gtg{\isacharunderscore}{\kern0pt}sh}\ \isavar{Ax}\ {\isacharparenleft}{\kern0pt}{\isasymturnstile}{\isacharparenright}{\kern0pt}{\isacharparenright}{\kern0pt}}%
}%
\SNIP{Hybrids-Paper-Statements:thm:sat-via1-0}{%
\isakeywordONE{thm}\isamarkupfalse%
\ sat{\isacharunderscore}{\kern0pt}via{\isadigit{1}}%
\isanewline%
}%
\SNIP{Hybrids-Paper-Statements:thm:sat-via1-1}{%
\isa{{\isasymlbrakk}{\isasymAnd}\isabound{{\isasymDelta}}{\isachardot}{\kern0pt}\ \isaconst{prf{\isacharunderscore}{\kern0pt}derives{\isachardot}{\kern0pt}entails}\ \isaconst{rga{\isachardot}{\kern0pt}derives}\ \isabound{{\isasymDelta}}\ \isavar{a}\ {\isasymLongrightarrow}\ \isaconst{prf{\isacharunderscore}{\kern0pt}derives{\isachardot}{\kern0pt}entails}\ \isaconst{rga{\isachardot}{\kern0pt}derives}\ \isabound{{\isasymDelta}}\ \isavar{c}{\isacharsemicolon}{\kern0pt}\ \isavar{{\isasymGamma}}\ {\isasymturnstile}\ \isavar{a}{\isacharsemicolon}{\kern0pt}\ \isaconst{wft}\ \isavar{a}{\isasymrbrakk}\ {\isasymLongrightarrow}\ \isavar{{\isasymGamma}}\ {\isasymturnstile}\ \isavar{c}}%
}%
\SNIP{Hybrids-Paper-Statements:thm:sat-via2-0}{%
\isakeywordONE{thm}\isamarkupfalse%
\ sat{\isacharunderscore}{\kern0pt}via{\isadigit{2}}%
\isanewline%
}%
\SNIP{Hybrids-Paper-Statements:thm:sat-via2-1}{%
\isa{{\isasymlbrakk}{\isasymAnd}\isabound{{\isasymDelta}}{\isachardot}{\kern0pt}\ {\isasymlbrakk}\isaconst{prf{\isacharunderscore}{\kern0pt}derives{\isachardot}{\kern0pt}entails}\ \isaconst{rga{\isachardot}{\kern0pt}derives}\ \isabound{{\isasymDelta}}\ \isavar{a}{\isacharsemicolon}{\kern0pt}\ \isaconst{prf{\isacharunderscore}{\kern0pt}derives{\isachardot}{\kern0pt}entails}\ \isaconst{rga{\isachardot}{\kern0pt}derives}\ \isabound{{\isasymDelta}}\ \isavar{b}{\isasymrbrakk}\ {\isasymLongrightarrow}\ \isaconst{prf{\isacharunderscore}{\kern0pt}derives{\isachardot}{\kern0pt}entails}\ \isaconst{rga{\isachardot}{\kern0pt}derives}\ \isabound{{\isasymDelta}}\ \isavar{c}{\isacharsemicolon}{\kern0pt}\ \isavar{{\isasymGamma}}\ {\isasymturnstile}\ \isavar{a}{\isacharsemicolon}{\kern0pt}\ \isavar{{\isasymGamma}}\ {\isasymturnstile}\ \isavar{b}{\isacharsemicolon}{\kern0pt}\ \isaconst{wft}\ \isavar{a}{\isacharsemicolon}{\kern0pt}\ \isaconst{wft}\ \isavar{b}{\isasymrbrakk}\ {\isasymLongrightarrow}\ \isavar{{\isasymGamma}}\ {\isasymturnstile}\ \isavar{c}}%
}%
\SNIP{Hybrids-Paper-Statements:thm:zsx-bic-neg-0}{%
\isakeywordONE{thm}\isamarkupfalse%
\ zsx{\isacharunderscore}{\kern0pt}bic{\isacharunderscore}{\kern0pt}neg%
\isanewline%
}%
\SNIP{Hybrids-Paper-Statements:thm:zsx-bic-neg-1}{%
\isa{\isaconst{zsx{\isacharunderscore}{\kern0pt}bic}\ \isavar{{\isasymGamma}}\ \isavar{s}\ \isavar{t}\ {\isasymLongrightarrow}\ \isaconst{zsx{\isacharunderscore}{\kern0pt}bic}\ \isavar{{\isasymGamma}}\ {\isacharparenleft}{\kern0pt}\isactrlbold {\isasymnot}\isavar{s}{\isacharparenright}{\kern0pt}\ {\isacharparenleft}{\kern0pt}\isactrlbold {\isasymnot}\isavar{t}{\isacharparenright}{\kern0pt}}%
}%
\SNIP{Hybrids-Paper-Statements:thm:zsx-bic-or-0}{%
\isakeywordONE{thm}\isamarkupfalse%
\ zsx{\isacharunderscore}{\kern0pt}bic{\isacharunderscore}{\kern0pt}or%
\isanewline%
}%
\SNIP{Hybrids-Paper-Statements:thm:zsx-bic-or-1}{%
\isa{{\isasymlbrakk}\isafree{W}\ \isavar{a}{\isacharsemicolon}{\kern0pt}\ \isafree{W}\ \isavar{b}{\isacharsemicolon}{\kern0pt}\ \isafree{W}\ \isavar{a{\isacharprime}{\kern0pt}}{\isacharsemicolon}{\kern0pt}\ \isafree{W}\ \isavar{b{\isacharprime}{\kern0pt}}{\isacharsemicolon}{\kern0pt}\ {\isasymAnd}\isabound{{\isasymDelta}}{\isachardot}{\kern0pt}\ {\isasymlbrakk}\isavar{{\isasymGamma}}\ {\isacharbar}{\kern0pt}{\isasymsubseteq}{\isacharbar}{\kern0pt}\ \isabound{{\isasymDelta}}{\isacharsemicolon}{\kern0pt}\ \isaconst{wfcW}\ \isafree{W}\ \isabound{{\isasymDelta}}{\isasymrbrakk}\ {\isasymLongrightarrow}\ \isaconst{zsx{\isacharunderscore}{\kern0pt}bic}\ \isabound{{\isasymDelta}}\ \isavar{a}\ \isavar{a{\isacharprime}{\kern0pt}}{\isacharsemicolon}{\kern0pt}\ {\isasymAnd}\isabound{{\isasymDelta}}{\isachardot}{\kern0pt}\ {\isasymlbrakk}\isavar{{\isasymGamma}}\ {\isacharbar}{\kern0pt}{\isasymsubseteq}{\isacharbar}{\kern0pt}\ \isabound{{\isasymDelta}}{\isacharsemicolon}{\kern0pt}\ \isaconst{wfcW}\ \isafree{W}\ \isabound{{\isasymDelta}}{\isasymrbrakk}\ {\isasymLongrightarrow}\ \isaconst{zsx{\isacharunderscore}{\kern0pt}bic}\ \isabound{{\isasymDelta}}\ \isavar{b}\ \isavar{b{\isacharprime}{\kern0pt}}{\isacharsemicolon}{\kern0pt}\ \isaconst{wfcW}\ \isafree{W}\ \isavar{{\isasymGamma}}{\isasymrbrakk}\ {\isasymLongrightarrow}\ \isaconst{zsx{\isacharunderscore}{\kern0pt}bic}\ \isavar{{\isasymGamma}}\ {\isacharparenleft}{\kern0pt}\isavar{a}\ \isactrlbold {\isasymor}\ \isavar{b}{\isacharparenright}{\kern0pt}\ {\isacharparenleft}{\kern0pt}\isavar{a{\isacharprime}{\kern0pt}}\ \isactrlbold {\isasymor}\ \isavar{b{\isacharprime}{\kern0pt}}{\isacharparenright}{\kern0pt}}%
}%
\SNIP{Hybrids-Paper-Statements:thm:zsx-bic-trans-0}{%
\isakeywordONE{thm}\isamarkupfalse%
\ zsx{\isacharunderscore}{\kern0pt}bic{\isacharunderscore}{\kern0pt}trans%
\isanewline%
}%
\SNIP{Hybrids-Paper-Statements:thm:zsx-bic-trans-1}{%
\isa{{\isasymlbrakk}\isaconst{zsx{\isacharunderscore}{\kern0pt}bic}\ \isavar{{\isasymGamma}}\ \isavar{a}\ \isavar{b}{\isacharsemicolon}{\kern0pt}\ \isaconst{zsx{\isacharunderscore}{\kern0pt}bic}\ \isavar{{\isasymGamma}}\ \isavar{b}\ \isavar{c}{\isasymrbrakk}\ {\isasymLongrightarrow}\ \isaconst{zsx{\isacharunderscore}{\kern0pt}bic}\ \isavar{{\isasymGamma}}\ \isavar{a}\ \isavar{c}}%
}%
\SNIP{Hybrids-Paper-Statements:thm:g-via0+1-0}{%
\isakeywordONE{thm}\isamarkupfalse%
\ g{\isacharunderscore}{\kern0pt}via{\isadigit{0}}%
\isanewline%
}%
\SNIP{Hybrids-Paper-Statements:thm:g-via0+1-1}{%
\isa{{\isacharparenleft}{\kern0pt}{\isasymAnd}\isabound{{\isasymDelta}}{\isachardot}{\kern0pt}\ \isaconst{prf{\isacharunderscore}{\kern0pt}derives{\isachardot}{\kern0pt}entails}\ \isaconst{rga{\isachardot}{\kern0pt}derives}\ \isabound{{\isasymDelta}}\ \isavar{c}{\isacharparenright}{\kern0pt}\ {\isasymLongrightarrow}\ \isavar{{\isasymGamma}}\ {\isasymturnstile}\ \isavar{c}}%
}%
\SNIP{Hybrids-Paper-Statements:thm:g-wff+1-0}{%
\isakeywordONE{thm}\isamarkupfalse%
\ g{\isacharunderscore}{\kern0pt}wff%
\isanewline%
}%
\SNIP{Hybrids-Paper-Statements:thm:g-wff+1-1}{%
\isa{\isavar{{\isasymGamma}}\ {\isasymturnstile}\ \isavar{c}\ {\isasymLongrightarrow}\ \isafree{W}\ \isavar{c}}%
}%
\SNIP{Hybrids-Paper-Statements:thm:ir-allE+3-0}{%
\isakeywordONE{thm}\isamarkupfalse%
\ ir{\isacharunderscore}{\kern0pt}allE%
\isanewline%
}%
\SNIP{Hybrids-Paper-Statements:thm:ir-allE+3-1}{%
\isa{{\isasymlbrakk}\isavar{{\isasymGamma}}\ {\isasymturnstile}\ \isactrlbold A\ \isactrlbold {\isasymcdot}\ \isavar{f}{\isacharsemicolon}{\kern0pt}\ \isavar{{\isasymGamma}}\ {\isasymturnstile}\ \isavar{a}\ \isactrlbold N{\isasymrbrakk}\ {\isasymLongrightarrow}\ \isavar{{\isasymGamma}}\ {\isasymturnstile}\ \isavar{f}\ \isactrlbold {\isasymcdot}\ \isavar{a}}%
}%
\SNIP{Hybrids-Paper-Statements:thm:ir-allI+3-0}{%
\isakeywordONE{thm}\isamarkupfalse%
\ ir{\isacharunderscore}{\kern0pt}allI%
\isanewline%
}%
\SNIP{Hybrids-Paper-Statements:thm:ir-allI+3-1}{%
\isa{\isactrlbold v\isactrlsub {\isadigit{0}}\ \isactrlbold N\ {\isasymtriangleright}\ {\isasymupharpoonleft}\isavar{{\isasymGamma}}\ {\isasymturnstile}\ {\isacharparenleft}{\kern0pt}{\isasymupharpoonleft}\isavar{f}{\isacharparenright}{\kern0pt}\ \isactrlbold {\isasymcdot}\ \isactrlbold v\isactrlsub {\isadigit{0}}\ {\isasymLongrightarrow}\ \isavar{{\isasymGamma}}\ {\isasymturnstile}\ \isactrlbold A\ \isactrlbold {\isasymcdot}\ \isavar{f}}%
}%
\SNIP{Hybrids-Paper-Statements:thm:ir-boolI+3-0}{%
\isakeywordONE{thm}\isamarkupfalse%
\ ir{\isacharunderscore}{\kern0pt}boolI%
\isanewline%
}%
\SNIP{Hybrids-Paper-Statements:thm:ir-boolI+3-1}{%
\isa{\isavar{{\isasymGamma}}\ {\isasymturnstile}\ \isavar{a}\ \isactrlbold {\isasymor}\ \isactrlbold {\isasymnot}\isavar{a}\ {\isasymLongrightarrow}\ \isavar{{\isasymGamma}}\ {\isasymturnstile}\ \isavar{a}\ \isactrlbold B}%
}%
\SNIP{Hybrids-Paper-Statements:thm:ir-conv+3-0}{%
\isakeywordONE{thm}\isamarkupfalse%
\ ir{\isacharunderscore}{\kern0pt}conv%
\isanewline%
}%
\SNIP{Hybrids-Paper-Statements:thm:ir-conv+3-1}{%
\isa{{\isasymlbrakk}\isavar{{\isasymGamma}}\ {\isasymturnstile}\ \isavar{c{\isacharprime}{\kern0pt}}{\isacharsemicolon}{\kern0pt}\ \isafree{HS}\ \isavar{c}\ \isavar{c{\isacharprime}{\kern0pt}}{\isasymrbrakk}\ {\isasymLongrightarrow}\ \isavar{{\isasymGamma}}\ {\isasymturnstile}\ \isavar{c}}%
}%
\SNIP{Hybrids-Paper-Statements:thm:ir-convE+3-0}{%
\isakeywordONE{thm}\isamarkupfalse%
\ ir{\isacharunderscore}{\kern0pt}convE%
\isanewline%
}%
\SNIP{Hybrids-Paper-Statements:thm:ir-convE+3-1}{%
\isa{{\isasymlbrakk}\isavar{{\isasymGamma}}\ {\isasymturnstile}\ \isavar{c}{\isacharsemicolon}{\kern0pt}\ \isafree{HS}\ \isavar{c}\ \isavar{c{\isacharprime}{\kern0pt}}{\isasymrbrakk}\ {\isasymLongrightarrow}\ \isavar{{\isasymGamma}}\ {\isasymturnstile}\ \isavar{c{\isacharprime}{\kern0pt}}}%
}%
\SNIP{Hybrids-Paper-Statements:thm:ir-conv-neg+3-0}{%
\isakeywordONE{thm}\isamarkupfalse%
\ ir{\isacharunderscore}{\kern0pt}conv{\isacharunderscore}{\kern0pt}neg%
\isanewline%
}%
\SNIP{Hybrids-Paper-Statements:thm:ir-conv-neg+3-1}{%
\isa{{\isasymlbrakk}\isavar{{\isasymGamma}}\ {\isasymturnstile}\ \isactrlbold {\isasymnot}\isavar{c{\isacharprime}{\kern0pt}}{\isacharsemicolon}{\kern0pt}\ \isafree{HS}\ \isavar{c}\ \isavar{c{\isacharprime}{\kern0pt}}{\isasymrbrakk}\ {\isasymLongrightarrow}\ \isavar{{\isasymGamma}}\ {\isasymturnstile}\ \isactrlbold {\isasymnot}\isavar{c}}%
}%
\SNIP{Hybrids-Paper-Statements:thm:ir-conv-negE+3-0}{%
\isakeywordONE{thm}\isamarkupfalse%
\ ir{\isacharunderscore}{\kern0pt}conv{\isacharunderscore}{\kern0pt}negE%
\isanewline%
}%
\SNIP{Hybrids-Paper-Statements:thm:ir-conv-negE+3-1}{%
\isa{{\isasymlbrakk}\isavar{{\isasymGamma}}\ {\isasymturnstile}\ \isactrlbold {\isasymnot}\isavar{c}{\isacharsemicolon}{\kern0pt}\ \isafree{HS}\ \isavar{c}\ \isavar{c{\isacharprime}{\kern0pt}}{\isasymrbrakk}\ {\isasymLongrightarrow}\ \isavar{{\isasymGamma}}\ {\isasymturnstile}\ \isactrlbold {\isasymnot}\isavar{c{\isacharprime}{\kern0pt}}}%
}%
\SNIP{Hybrids-Paper-Statements:thm:ir-cut+3-0}{%
\isakeywordONE{thm}\isamarkupfalse%
\ ir{\isacharunderscore}{\kern0pt}cut%
\isanewline%
}%
\SNIP{Hybrids-Paper-Statements:thm:ir-cut+3-1}{%
\isa{{\isasymlbrakk}\isavar{{\isasymGamma}}\ {\isasymturnstile}\ \isavar{a}{\isacharsemicolon}{\kern0pt}\ \isavar{a}\ {\isasymtriangleright}\ \isavar{{\isasymGamma}}\ {\isasymturnstile}\ \isavar{c}{\isasymrbrakk}\ {\isasymLongrightarrow}\ \isavar{{\isasymGamma}}\ {\isasymturnstile}\ \isavar{c}}%
}%
\SNIP{Hybrids-Paper-Statements:thm:ir-disjE1+3-0}{%
\isakeywordONE{thm}\isamarkupfalse%
\ ir{\isacharunderscore}{\kern0pt}disjE{\isadigit{1}}%
\isanewline%
}%
\SNIP{Hybrids-Paper-Statements:thm:ir-disjE1+3-1}{%
\isa{{\isasymlbrakk}\isavar{{\isasymGamma}}\ {\isasymturnstile}\ \isavar{a}\ \isactrlbold {\isasymor}\ \isavar{b}{\isacharsemicolon}{\kern0pt}\ \isavar{a}\ {\isasymtriangleright}\ \isavar{{\isasymGamma}}\ {\isasymturnstile}\ \isavar{c}{\isacharsemicolon}{\kern0pt}\ \isavar{b}\ {\isasymtriangleright}\ \isavar{{\isasymGamma}}\ {\isasymturnstile}\ \isavar{c}{\isasymrbrakk}\ {\isasymLongrightarrow}\ \isavar{{\isasymGamma}}\ {\isasymturnstile}\ \isavar{c}}%
}%
\SNIP{Hybrids-Paper-Statements:thm:ir-disjE2+3-0}{%
\isakeywordONE{thm}\isamarkupfalse%
\ ir{\isacharunderscore}{\kern0pt}disjE{\isadigit{2}}%
\isanewline%
}%
\SNIP{Hybrids-Paper-Statements:thm:ir-disjE2+3-1}{%
\isa{\isavar{{\isasymGamma}}\ {\isasymturnstile}\ \isactrlbold {\isasymnot}{\isacharparenleft}{\kern0pt}\isavar{a}\ \isactrlbold {\isasymor}\ \isavar{b}{\isacharparenright}{\kern0pt}\ {\isasymLongrightarrow}\ \isavar{{\isasymGamma}}\ {\isasymturnstile}\ \isactrlbold {\isasymnot}\isavar{a}}%
}%
\SNIP{Hybrids-Paper-Statements:thm:ir-disjE3+3-0}{%
\isakeywordONE{thm}\isamarkupfalse%
\ ir{\isacharunderscore}{\kern0pt}disjE{\isadigit{3}}%
\isanewline%
}%
\SNIP{Hybrids-Paper-Statements:thm:ir-disjE3+3-1}{%
\isa{\isavar{{\isasymGamma}}\ {\isasymturnstile}\ \isactrlbold {\isasymnot}{\isacharparenleft}{\kern0pt}\isavar{a}\ \isactrlbold {\isasymor}\ \isavar{b}{\isacharparenright}{\kern0pt}\ {\isasymLongrightarrow}\ \isavar{{\isasymGamma}}\ {\isasymturnstile}\ \isactrlbold {\isasymnot}\isavar{b}}%
}%
\SNIP{Hybrids-Paper-Statements:thm:ir-disjI1+3-0}{%
\isakeywordONE{thm}\isamarkupfalse%
\ ir{\isacharunderscore}{\kern0pt}disjI{\isadigit{1}}%
\isanewline%
}%
\SNIP{Hybrids-Paper-Statements:thm:ir-disjI1+3-1}{%
\isa{{\isasymlbrakk}\isavar{{\isasymGamma}}\ {\isasymturnstile}\ \isavar{a}{\isacharsemicolon}{\kern0pt}\ \isafree{W}\ \isavar{b}{\isasymrbrakk}\ {\isasymLongrightarrow}\ \isavar{{\isasymGamma}}\ {\isasymturnstile}\ \isavar{a}\ \isactrlbold {\isasymor}\ \isavar{b}}%
}%
\SNIP{Hybrids-Paper-Statements:thm:ir-disjI2+3-0}{%
\isakeywordONE{thm}\isamarkupfalse%
\ ir{\isacharunderscore}{\kern0pt}disjI{\isadigit{2}}%
\isanewline%
}%
\SNIP{Hybrids-Paper-Statements:thm:ir-disjI2+3-1}{%
\isa{{\isasymlbrakk}\isavar{{\isasymGamma}}\ {\isasymturnstile}\ \isavar{b}{\isacharsemicolon}{\kern0pt}\ \isafree{W}\ \isavar{a}{\isasymrbrakk}\ {\isasymLongrightarrow}\ \isavar{{\isasymGamma}}\ {\isasymturnstile}\ \isavar{a}\ \isactrlbold {\isasymor}\ \isavar{b}}%
}%
\SNIP{Hybrids-Paper-Statements:thm:ir-disjI3+3-0}{%
\isakeywordONE{thm}\isamarkupfalse%
\ ir{\isacharunderscore}{\kern0pt}disjI{\isadigit{3}}%
\isanewline%
}%
\SNIP{Hybrids-Paper-Statements:thm:ir-disjI3+3-1}{%
\isa{{\isasymlbrakk}\isavar{{\isasymGamma}}\ {\isasymturnstile}\ \isactrlbold {\isasymnot}\isavar{a}{\isacharsemicolon}{\kern0pt}\ \isavar{{\isasymGamma}}\ {\isasymturnstile}\ \isactrlbold {\isasymnot}\isavar{b}{\isasymrbrakk}\ {\isasymLongrightarrow}\ \isavar{{\isasymGamma}}\ {\isasymturnstile}\ \isactrlbold {\isasymnot}{\isacharparenleft}{\kern0pt}\isavar{a}\ \isactrlbold {\isasymor}\ \isavar{b}{\isacharparenright}{\kern0pt}}%
}%
\SNIP{Hybrids-Paper-Statements:thm:ir-dnegE+3-0}{%
\isakeywordONE{thm}\isamarkupfalse%
\ ir{\isacharunderscore}{\kern0pt}dnegE%
\isanewline%
}%
\SNIP{Hybrids-Paper-Statements:thm:ir-dnegE+3-1}{%
\isa{\isavar{{\isasymGamma}}\ {\isasymturnstile}\ \isactrlbold {\isasymnot}\isactrlbold {\isasymnot}\isavar{a}\ {\isasymLongrightarrow}\ \isavar{{\isasymGamma}}\ {\isasymturnstile}\ \isavar{a}}%
}%
\SNIP{Hybrids-Paper-Statements:thm:ir-dnegI+3-0}{%
\isakeywordONE{thm}\isamarkupfalse%
\ ir{\isacharunderscore}{\kern0pt}dnegI%
\isanewline%
}%
\SNIP{Hybrids-Paper-Statements:thm:ir-dnegI+3-1}{%
\isa{\isavar{{\isasymGamma}}\ {\isasymturnstile}\ \isavar{a}\ {\isasymLongrightarrow}\ \isavar{{\isasymGamma}}\ {\isasymturnstile}\ \isactrlbold {\isasymnot}\isactrlbold {\isasymnot}\isavar{a}}%
}%
\SNIP{Hybrids-Paper-Statements:thm:ir-eqTI+3-0}{%
\isakeywordONE{thm}\isamarkupfalse%
\ ir{\isacharunderscore}{\kern0pt}eqTI%
\isanewline%
}%
\SNIP{Hybrids-Paper-Statements:thm:ir-eqTI+3-1}{%
\isa{{\isasymlbrakk}\isavar{{\isasymGamma}}\ {\isasymturnstile}\ \isavar{a}\ \isactrlbold N{\isacharsemicolon}{\kern0pt}\ \isavar{{\isasymGamma}}\ {\isasymturnstile}\ \isavar{b}\ \isactrlbold N{\isasymrbrakk}\ {\isasymLongrightarrow}\ \isavar{{\isasymGamma}}\ {\isasymturnstile}\ \isavar{a}\ \isactrlbold {\isacharequal}{\kern0pt}\ \isavar{b}\ \isactrlbold B}%
}%
\SNIP{Hybrids-Paper-Statements:thm:ir-hyp+3-0}{%
\isakeywordONE{thm}\isamarkupfalse%
\ ir{\isacharunderscore}{\kern0pt}hyp%
\isanewline%
}%
\SNIP{Hybrids-Paper-Statements:thm:ir-hyp+3-1}{%
\isa{\isafree{W}\ \isavar{c}\ {\isasymLongrightarrow}\ \isavar{c}\ {\isasymtriangleright}\ \isavar{{\isasymGamma}}\ {\isasymturnstile}\ \isavar{c}}%
}%
\SNIP{Hybrids-Paper-Statements:thm:ir-impI-bool+3-0}{%
\isakeywordONE{thm}\isamarkupfalse%
\ ir{\isacharunderscore}{\kern0pt}impI{\isacharunderscore}{\kern0pt}bool%
\isanewline%
}%
\SNIP{Hybrids-Paper-Statements:thm:ir-impI-bool+3-1}{%
\isa{{\isasymlbrakk}\isavar{{\isasymGamma}}\ {\isasymturnstile}\ \isavar{a}\ \isactrlbold B{\isacharsemicolon}{\kern0pt}\ \isavar{a}\ {\isasymtriangleright}\ \isavar{{\isasymGamma}}\ {\isasymturnstile}\ \isavar{c}{\isasymrbrakk}\ {\isasymLongrightarrow}\ \isavar{{\isasymGamma}}\ {\isasymturnstile}\ \isavar{a}\ \isactrlbold {\isasymlongrightarrow}\ \isavar{c}}%
}%
\SNIP{Hybrids-Paper-Statements:thm:ir-impTI+3-0}{%
\isakeywordONE{thm}\isamarkupfalse%
\ ir{\isacharunderscore}{\kern0pt}impTI%
\isanewline%
}%
\SNIP{Hybrids-Paper-Statements:thm:ir-impTI+3-1}{%
\isa{{\isasymlbrakk}\isavar{{\isasymGamma}}\ {\isasymturnstile}\ \isavar{a}\ \isactrlbold B{\isacharsemicolon}{\kern0pt}\ \isavar{{\isasymGamma}}\ {\isasymturnstile}\ \isavar{b}\ \isactrlbold B{\isasymrbrakk}\ {\isasymLongrightarrow}\ \isavar{{\isasymGamma}}\ {\isasymturnstile}\ \isavar{a}\ \isactrlbold {\isasymlongrightarrow}\ \isavar{b}\ \isactrlbold B}%
}%
\SNIP{Hybrids-Paper-Statements:thm:ir-mp+3-0}{%
\isakeywordONE{thm}\isamarkupfalse%
\ ir{\isacharunderscore}{\kern0pt}mp%
\isanewline%
}%
\SNIP{Hybrids-Paper-Statements:thm:ir-mp+3-1}{%
\isa{{\isasymlbrakk}\isavar{{\isasymGamma}}\ {\isasymturnstile}\ \isavar{a}\ \isactrlbold {\isasymlongrightarrow}\ \isavar{c}{\isacharsemicolon}{\kern0pt}\ \isavar{{\isasymGamma}}\ {\isasymturnstile}\ \isavar{a}{\isacharsemicolon}{\kern0pt}\ \isafree{W}\ \isavar{c}{\isasymrbrakk}\ {\isasymLongrightarrow}\ \isavar{{\isasymGamma}}\ {\isasymturnstile}\ \isavar{c}}%
}%
\SNIP{Hybrids-Paper-Statements:thm:ir-negE+3-0}{%
\isakeywordONE{thm}\isamarkupfalse%
\ ir{\isacharunderscore}{\kern0pt}negE%
\isanewline%
}%
\SNIP{Hybrids-Paper-Statements:thm:ir-negE+3-1}{%
\isa{{\isasymlbrakk}\isavar{{\isasymGamma}}\ {\isasymturnstile}\ \isactrlbold {\isasymnot}\isavar{a}{\isacharsemicolon}{\kern0pt}\ \isavar{{\isasymGamma}}\ {\isasymturnstile}\ \isavar{a}{\isacharsemicolon}{\kern0pt}\ \isafree{W}\ \isavar{c}{\isasymrbrakk}\ {\isasymLongrightarrow}\ \isavar{{\isasymGamma}}\ {\isasymturnstile}\ \isavar{c}}%
}%
\SNIP{Hybrids-Paper-Statements:thm:ir-negTI+3-0}{%
\isakeywordONE{thm}\isamarkupfalse%
\ ir{\isacharunderscore}{\kern0pt}negTI%
\isanewline%
}%
\SNIP{Hybrids-Paper-Statements:thm:ir-negTI+3-1}{%
\isa{\isavar{{\isasymGamma}}\ {\isasymturnstile}\ \isavar{a}\ \isactrlbold B\ {\isasymLongrightarrow}\ \isavar{{\isasymGamma}}\ {\isasymturnstile}\ \isactrlbold {\isasymnot}\isavar{a}\ \isactrlbold B}%
}%
\SNIP{Hybrids-Paper-Statements:thm:ir-not-allE+3-0}{%
\isakeywordONE{thm}\isamarkupfalse%
\ ir{\isacharunderscore}{\kern0pt}not{\isacharunderscore}{\kern0pt}allE%
\isanewline%
}%
\SNIP{Hybrids-Paper-Statements:thm:ir-not-allE+3-1}{%
\isa{{\isasymlbrakk}\isavar{{\isasymGamma}}\ {\isasymturnstile}\ \isactrlbold {\isasymnot}\isactrlbold A\ \isactrlbold {\isasymcdot}\ \isavar{f}{\isacharsemicolon}{\kern0pt}\ \isactrlbold v\isactrlsub {\isadigit{0}}\ \isactrlbold N\ {\isasymtriangleright}\ \isactrlbold {\isasymnot}{\isacharparenleft}{\kern0pt}{\isasymupharpoonleft}\isavar{f}{\isacharparenright}{\kern0pt}\ \isactrlbold {\isasymcdot}\ \isactrlbold v\isactrlsub {\isadigit{0}}\ {\isasymtriangleright}\ {\isasymupharpoonleft}\isavar{{\isasymGamma}}\ {\isasymturnstile}\ {\isasymupharpoonleft}\isavar{c}{\isasymrbrakk}\ {\isasymLongrightarrow}\ \isavar{{\isasymGamma}}\ {\isasymturnstile}\ \isavar{c}}%
}%
\SNIP{Hybrids-Paper-Statements:thm:ir-not-allI+3-0}{%
\isakeywordONE{thm}\isamarkupfalse%
\ ir{\isacharunderscore}{\kern0pt}not{\isacharunderscore}{\kern0pt}allI%
\isanewline%
}%
\SNIP{Hybrids-Paper-Statements:thm:ir-not-allI+3-1}{%
\isa{{\isasymlbrakk}\isavar{{\isasymGamma}}\ {\isasymturnstile}\ \isactrlbold {\isasymnot}\isavar{f}\ \isactrlbold {\isasymcdot}\ \isavar{a}{\isacharsemicolon}{\kern0pt}\ \isavar{{\isasymGamma}}\ {\isasymturnstile}\ \isavar{a}\ \isactrlbold N{\isasymrbrakk}\ {\isasymLongrightarrow}\ \isavar{{\isasymGamma}}\ {\isasymturnstile}\ \isactrlbold {\isasymnot}\isactrlbold A\ \isactrlbold {\isasymcdot}\ \isavar{f}}%
}%
\SNIP{Hybrids-Paper-Statements:thm:ir-orTI+3-0}{%
\isakeywordONE{thm}\isamarkupfalse%
\ ir{\isacharunderscore}{\kern0pt}orTI%
\isanewline%
}%
\SNIP{Hybrids-Paper-Statements:thm:ir-orTI+3-1}{%
\isa{{\isasymlbrakk}\isavar{{\isasymGamma}}\ {\isasymturnstile}\ \isavar{a}\ \isactrlbold B{\isacharsemicolon}{\kern0pt}\ \isavar{{\isasymGamma}}\ {\isasymturnstile}\ \isavar{b}\ \isactrlbold B{\isasymrbrakk}\ {\isasymLongrightarrow}\ \isavar{{\isasymGamma}}\ {\isasymturnstile}\ \isavar{a}\ \isactrlbold {\isasymor}\ \isavar{b}\ \isactrlbold B}%
}%
\SNIP{Hybrids-Paper-Statements:thm:ir-sub1+3-0}{%
\isakeywordONE{thm}\isamarkupfalse%
\ ir{\isacharunderscore}{\kern0pt}sub{\isadigit{1}}%
\isanewline%
}%
\SNIP{Hybrids-Paper-Statements:thm:ir-sub1+3-1}{%
\isa{{\isasymlbrakk}\isavar{{\isasymGamma}}\ {\isasymturnstile}\ \isavar{c}{\isacharsemicolon}{\kern0pt}\ \isaconst{wfcW}\ \isafree{W}\ \isavar{{\isasymGamma}}{\isacharsemicolon}{\kern0pt}\ \isafree{W}\ \isavar{s}{\isasymrbrakk}\ {\isasymLongrightarrow}\ {\isacharbrackleft}{\kern0pt}\isavar{v}{\isasymZpinj}\isavar{s}{\isacharbrackright}{\kern0pt}\isavar{{\isasymGamma}}\ {\isasymturnstile}\ {\isacharbrackleft}{\kern0pt}\isavar{v}{\isasymZpinj}\isavar{s}{\isacharbrackright}{\kern0pt}\isavar{c}}%
}%
\SNIP{Hybrids-Paper-Statements:thm:ir-subf+3-0}{%
\isakeywordONE{thm}\isamarkupfalse%
\ ir{\isacharunderscore}{\kern0pt}subf%
\isanewline%
}%
\SNIP{Hybrids-Paper-Statements:thm:ir-subf+3-1}{%
\isa{{\isasymlbrakk}\isavar{{\isasymGamma}}\ {\isasymturnstile}\ \isavar{c}{\isacharsemicolon}{\kern0pt}\ \isaconst{wfcW}\ \isafree{W}\ \isavar{{\isasymGamma}}{\isacharsemicolon}{\kern0pt}\ {\isasymAnd}\isabound{v}{\isachardot}{\kern0pt}\ \isafree{W}\ {\isacharparenleft}{\kern0pt}\isavar{{\isasymsigma}}\ \isabound{v}{\isacharparenright}{\kern0pt}{\isasymrbrakk}\ {\isasymLongrightarrow}\ {\isacharparenleft}{\kern0pt}{\isasymdownharpoonleft}{\isacharparenright}{\kern0pt}\ \isavar{{\isasymsigma}}\ {\isacharbar}{\kern0pt}{\isacharbackquote}{\kern0pt}{\isacharbar}{\kern0pt}\ \isavar{{\isasymGamma}}\ {\isasymturnstile}\ \isavar{{\isasymsigma}}\ {\isasymdownharpoonleft}\ \isavar{c}}%
}%
\SNIP{Hybrids-Paper-Statements:thm:ir-suc-ne0+3-0}{%
\isakeywordONE{thm}\isamarkupfalse%
\ ir{\isacharunderscore}{\kern0pt}suc{\isacharunderscore}{\kern0pt}ne{\isadigit{0}}%
\isanewline%
}%
\SNIP{Hybrids-Paper-Statements:thm:ir-suc-ne0+3-1}{%
\isa{\isavar{{\isasymGamma}}\ {\isasymturnstile}\ \isavar{a}\ \isactrlbold N\ {\isasymLongrightarrow}\ \isavar{{\isasymGamma}}\ {\isasymturnstile}\ \isactrlbold S\ \isavar{a}\ \isactrlbold {\isasymnoteq}\ \isactrlbold {\isadigit{0}}}%
}%
\SNIP{Hybrids-Paper-Statements:thm:ir-weaken0+2-0}{%
\isakeywordONE{thm}\isamarkupfalse%
\ ir{\isacharunderscore}{\kern0pt}weaken{\isadigit{0}}%
\isanewline%
}%
\SNIP{Hybrids-Paper-Statements:thm:ir-weaken0+2-1}{%
\isa{{\isasymemptyset}\ {\isasymturnstile}\ \isavar{c}\ {\isasymLongrightarrow}\ \isavar{{\isasymGamma}}\ {\isasymturnstile}\ \isavar{c}}%
}%
\SNIP{Hybrids-Paper-Statements:thm:ir-weaken-sub+3-0}{%
\isakeywordONE{thm}\isamarkupfalse%
\ ir{\isacharunderscore}{\kern0pt}weaken{\isacharunderscore}{\kern0pt}sub%
\isanewline%
}%
\SNIP{Hybrids-Paper-Statements:thm:ir-weaken-sub+3-1}{%
\isa{{\isasymlbrakk}\isavar{{\isasymGamma}}\ {\isasymturnstile}\ \isavar{c}{\isacharsemicolon}{\kern0pt}\ \isavar{{\isasymGamma}}\ {\isacharbar}{\kern0pt}{\isasymsubseteq}{\isacharbar}{\kern0pt}\ \isavar{{\isasymDelta}}{\isasymrbrakk}\ {\isasymLongrightarrow}\ \isavar{{\isasymDelta}}\ {\isasymturnstile}\ \isavar{c}}%
}%
\SNIP{Hybrids-Paper-Statements:thm:rga-embed+1-0}{%
\isakeywordONE{thm}\isamarkupfalse%
\ rga{\isacharunderscore}{\kern0pt}embed%
\isanewline%
}%
\SNIP{Hybrids-Paper-Statements:thm:rga-embed+1-1}{%
\isa{\isaconst{prf{\isacharunderscore}{\kern0pt}derives{\isachardot}{\kern0pt}entails}\ \isaconst{rga{\isachardot}{\kern0pt}derives}\ \isavar{H}\ \isavar{c}\ {\isasymLongrightarrow}\ \isavar{H}\ {\isasymturnstile}\ \isavar{c}}%
}%
\SNIP{Hybrids-Paper-Statements:context:gcalc-sig-beta-0}{%
\isakeywordONE{context}\isamarkupfalse%
\ gcalc{\isacharunderscore}{\kern0pt}sig{\isacharunderscore}{\kern0pt}beta%
}%
\SNIP{Hybrids-Paper-Statements:thm:gfold-acc-0-0}{%
\isakeywordONE{thm}\isamarkupfalse%
\ gfold{\isacharunderscore}{\kern0pt}acc{\isacharunderscore}{\kern0pt}{\isadigit{0}}%
\isanewline%
}%
\SNIP{Hybrids-Paper-Statements:thm:gfold-acc-0-1}{%
\isa{{\isasymlbrakk}\isaconst{wfcW}\ \isafree{W}\ \isavar{{\isasymGamma}}{\isacharsemicolon}{\kern0pt}\ \isafree{W}\ \isavar{m}{\isasymrbrakk}\ {\isasymLongrightarrow}\ \isavar{{\isasymGamma}}\ {\isasymturnstile}\ \isaconst{rga{\isachardot}{\kern0pt}gfold{\isacharunderscore}{\kern0pt}acc}\ \isavar{m}\ \isactrlbold {\isadigit{0}}}%
}%
\SNIP{Hybrids-Paper-Statements:thm:gfold-acc-E-0}{%
\isakeywordONE{thm}\isamarkupfalse%
\ gfold{\isacharunderscore}{\kern0pt}acc{\isacharunderscore}{\kern0pt}E%
\isanewline%
}%
\SNIP{Hybrids-Paper-Statements:thm:gfold-acc-E-1}{%
\isa{{\isasymlbrakk}\isavar{{\isasymGamma}}\ {\isasymturnstile}\ \isaconst{rga{\isachardot}{\kern0pt}gfold{\isacharunderscore}{\kern0pt}acc}\ \isavar{m}\ \isavar{x}{\isacharsemicolon}{\kern0pt}\ \isavar{{\isasymGamma}}\ {\isasymturnstile}\ \isavar{y}\ \isactrlbold N{\isacharsemicolon}{\kern0pt}\ \isavar{{\isasymGamma}}\ {\isasymturnstile}\ \isaconst{rga{\isachardot}{\kern0pt}gapSub}\ {\isacharparenleft}{\kern0pt}\isactrlbold S\ \isavar{y}{\isacharparenright}{\kern0pt}\ \isavar{x}\ \isactrlbold {\isacharequal}{\kern0pt}\ \isactrlbold {\isadigit{0}}{\isacharsemicolon}{\kern0pt}\ \isafree{W}\ \isavar{m}{\isasymrbrakk}\ {\isasymLongrightarrow}\ \isavar{{\isasymGamma}}\ {\isasymturnstile}\ \isavar{m}\ \isactrlbold {\isasymcdot}\ \isavar{y}}%
}%
\SNIP{Hybrids-Paper-Statements:thm:gfold-acc-S-0}{%
\isakeywordONE{thm}\isamarkupfalse%
\ gfold{\isacharunderscore}{\kern0pt}acc{\isacharunderscore}{\kern0pt}S%
\isanewline%
}%
\SNIP{Hybrids-Paper-Statements:thm:gfold-acc-S-1}{%
\isa{{\isasymlbrakk}\isaconst{wfcW}\ \isafree{W}\ \isavar{{\isasymGamma}}{\isacharsemicolon}{\kern0pt}\ \isafree{W}\ \isavar{m}{\isacharsemicolon}{\kern0pt}\ \isaconst{wft}\ \isavar{n}{\isacharsemicolon}{\kern0pt}\ \isavar{{\isasymGamma}}\ {\isasymturnstile}\ \isavar{n}\ \isactrlbold N{\isacharsemicolon}{\kern0pt}\ \isavar{{\isasymGamma}}\ {\isasymturnstile}\ \isaconst{rga{\isachardot}{\kern0pt}gfold{\isacharunderscore}{\kern0pt}acc}\ \isavar{m}\ \isavar{n}{\isacharsemicolon}{\kern0pt}\ \isavar{{\isasymGamma}}\ {\isasymturnstile}\ \isavar{m}\ \isactrlbold {\isasymcdot}\ \isavar{n}{\isasymrbrakk}\ {\isasymLongrightarrow}\ \isavar{{\isasymGamma}}\ {\isasymturnstile}\ \isaconst{rga{\isachardot}{\kern0pt}gfold{\isacharunderscore}{\kern0pt}acc}\ \isavar{m}\ {\isacharparenleft}{\kern0pt}\isactrlbold S\ \isavar{n}{\isacharparenright}{\kern0pt}}%
}%
\SNIP{Hybrids-Paper-Statements:thm:gfold-all-E-0}{%
\isakeywordONE{thm}\isamarkupfalse%
\ gfold{\isacharunderscore}{\kern0pt}all{\isacharunderscore}{\kern0pt}E%
\isanewline%
}%
\SNIP{Hybrids-Paper-Statements:thm:gfold-all-E-1}{%
\isa{{\isasymlbrakk}\isaconst{Syntax{\isacharunderscore}{\kern0pt}Term{\isachardot}{\kern0pt}closed}\ \isavar{NT}{\isacharsemicolon}{\kern0pt}\ \isafree{W}\ \isavar{NT}{\isacharsemicolon}{\kern0pt}\ \isavar{{\isasymGamma}}\ {\isasymturnstile}\ \isaconst{rga{\isachardot}{\kern0pt}ndAllT}\ \isavar{NT}\ \isavar{l}{\isacharsemicolon}{\kern0pt}\ \isavar{{\isasymGamma}}\ {\isasymturnstile}\ \isavar{m}\ \isactrlbold N{\isacharsemicolon}{\kern0pt}\ \isavar{{\isasymGamma}}\ {\isasymturnstile}\ \isaconst{rga{\isachardot}{\kern0pt}gapSub}\ {\isacharparenleft}{\kern0pt}\isactrlbold S\ \isavar{m}{\isacharparenright}{\kern0pt}\ {\isacharparenleft}{\kern0pt}\isaconst{rga{\isachardot}{\kern0pt}cmp}\ \isaconst{rga{\isachardot}{\kern0pt}length{\isacharunderscore}{\kern0pt}encIdx}\ \isactrlbold {\isasymcdot}\ \isavar{l}\ \isactrlbold {\isasymcdot}\ \isavar{l}{\isacharparenright}{\kern0pt}\ \isactrlbold {\isacharequal}{\kern0pt}\ \isactrlbold {\isadigit{0}}{\isasymrbrakk}\ {\isasymLongrightarrow}\ \isavar{{\isasymGamma}}\ {\isasymturnstile}\ \isavar{NT}\ \isactrlbold {\isasymcdot}\ \isaconst{rga{\isachardot}{\kern0pt}lstIdx}\ \isavar{l}\ \isavar{m}}%
}%
\SNIP{Hybrids-Paper-Statements:thm:gfold-all-cons-0}{%
\isakeywordONE{thm}\isamarkupfalse%
\ gfold{\isacharunderscore}{\kern0pt}all{\isacharunderscore}{\kern0pt}cons%
\isanewline%
}%
\SNIP{Hybrids-Paper-Statements:thm:gfold-all-cons-1}{%
\isa{{\isasymlbrakk}\isaconst{Syntax{\isacharunderscore}{\kern0pt}Term{\isachardot}{\kern0pt}closed}\ \isavar{NT}{\isacharsemicolon}{\kern0pt}\ \isafree{W}\ \isavar{NT}{\isacharsemicolon}{\kern0pt}\ \isaconst{wfcW}\ \isafree{W}\ \isavar{{\isasymGamma}}{\isacharsemicolon}{\kern0pt}\ \isavar{{\isasymGamma}}\ {\isasymturnstile}\ \isavar{h}\ \isactrlbold N{\isacharsemicolon}{\kern0pt}\ \isavar{{\isasymGamma}}\ {\isasymturnstile}\ \isavar{t}\ \isactrlbold N{\isacharsemicolon}{\kern0pt}\ \isaconst{wft}\ \isavar{h}{\isacharsemicolon}{\kern0pt}\ \isaconst{wft}\ \isavar{t}{\isacharsemicolon}{\kern0pt}\ \isavar{{\isasymGamma}}\ {\isasymturnstile}\ \isavar{NT}\ \isactrlbold {\isasymcdot}\ \isavar{h}{\isacharsemicolon}{\kern0pt}\ \isavar{{\isasymGamma}}\ {\isasymturnstile}\ \isaconst{rga{\isachardot}{\kern0pt}ndAllT}\ \isavar{NT}\ \isavar{t}{\isasymrbrakk}\ {\isasymLongrightarrow}\ \isavar{{\isasymGamma}}\ {\isasymturnstile}\ \isaconst{rga{\isachardot}{\kern0pt}ndAllT}\ \isavar{NT}\ {\isacharparenleft}{\kern0pt}\isaconst{rga{\isachardot}{\kern0pt}lstCons}\ \isavar{h}\ \isavar{t}{\isacharparenright}{\kern0pt}}%
}%
\SNIP{Hybrids-Paper-Statements:thm:gfold-all-nil-0}{%
\isakeywordONE{thm}\isamarkupfalse%
\ gfold{\isacharunderscore}{\kern0pt}all{\isacharunderscore}{\kern0pt}nil%
\isanewline%
}%
\SNIP{Hybrids-Paper-Statements:thm:gfold-all-nil-1}{%
\isa{{\isasymlbrakk}\isaconst{Syntax{\isacharunderscore}{\kern0pt}Term{\isachardot}{\kern0pt}closed}\ \isavar{NT}{\isacharsemicolon}{\kern0pt}\ \isafree{W}\ \isavar{NT}{\isacharsemicolon}{\kern0pt}\ \isaconst{wfcW}\ \isafree{W}\ \isavar{{\isasymGamma}}{\isasymrbrakk}\ {\isasymLongrightarrow}\ \isavar{{\isasymGamma}}\ {\isasymturnstile}\ \isaconst{rga{\isachardot}{\kern0pt}ndAllT}\ \isavar{NT}\ \isactrlbold {\isadigit{0}}}%
}%
\SNIP{Hybrids-Paper-Statements:thm:gfold-ball-nE-0}{%
\isakeywordONE{thm}\isamarkupfalse%
\ gfold{\isacharunderscore}{\kern0pt}ball{\isacharunderscore}{\kern0pt}nE%
\isanewline%
}%
\SNIP{Hybrids-Paper-Statements:thm:gfold-ball-nE-1}{%
\isa{{\isasymlbrakk}\isavar{{\isasymGamma}}\ {\isasymturnstile}\ \isactrlbold {\isasymnot}\isaconst{rga{\isachardot}{\kern0pt}gfold{\isacharunderscore}{\kern0pt}ball}\ \isavar{n}\ \isavar{Bd}{\isacharsemicolon}{\kern0pt}\ \isaconst{wfcW}\ \isafree{W}\ \isavar{{\isasymGamma}}{\isacharsemicolon}{\kern0pt}\ {\isasymAnd}\isabound{{\isasymDelta}}\ \isabound{x}{\isachardot}{\kern0pt}\ {\isasymlbrakk}\isaconst{wfcW}\ \isafree{W}\ \isabound{{\isasymDelta}}{\isacharsemicolon}{\kern0pt}\ {\isasymAnd}\isabound{{\isasymphi}}{\isachardot}{\kern0pt}\ \isavar{{\isasymGamma}}\ {\isasymturnstile}\ \isabound{{\isasymphi}}\ {\isasymLongrightarrow}\ \isabound{{\isasymDelta}}\ {\isasymturnstile}\ \isabound{{\isasymphi}}{\isacharsemicolon}{\kern0pt}\ \isaconst{wft}\ \isabound{x}{\isacharsemicolon}{\kern0pt}\ \isabound{{\isasymDelta}}\ {\isasymturnstile}\ \isabound{x}\ \isactrlbold N{\isacharsemicolon}{\kern0pt}\ \isabound{{\isasymDelta}}\ {\isasymturnstile}\ \isaconst{rga{\isachardot}{\kern0pt}gapSub}\ {\isacharparenleft}{\kern0pt}\isactrlbold S\ \isabound{x}{\isacharparenright}{\kern0pt}\ \isavar{n}\ \isactrlbold {\isacharequal}{\kern0pt}\ \isactrlbold {\isadigit{0}}{\isacharsemicolon}{\kern0pt}\ \isabound{{\isasymDelta}}\ {\isasymturnstile}\ \isactrlbold {\isasymnot}\isaconst{bsub}\ \isabound{x}\ \isavar{Bd}{\isasymrbrakk}\ {\isasymLongrightarrow}\ \isabound{{\isasymDelta}}\ {\isasymturnstile}\ \isavar{c}{\isasymrbrakk}\ {\isasymLongrightarrow}\ \isavar{{\isasymGamma}}\ {\isasymturnstile}\ \isavar{c}}%
}%
\SNIP{Hybrids-Paper-Statements:thm:gfold-step-0}{%
\isakeywordONE{thm}\isamarkupfalse%
\ gfold{\isacharunderscore}{\kern0pt}step%
\isanewline%
}%
\SNIP{Hybrids-Paper-Statements:thm:gfold-step-1}{%
\isa{{\isasymlbrakk}\isaconst{Syntax{\isacharunderscore}{\kern0pt}Term{\isachardot}{\kern0pt}closed}\ \isavar{NT}{\isacharsemicolon}{\kern0pt}\ \isafree{W}\ \isavar{NT}{\isacharsemicolon}{\kern0pt}\ \isaconst{wfcW}\ \isafree{W}\ \isavar{{\isasymDelta}}{\isacharsemicolon}{\kern0pt}\ \isaconst{wft}\ \isavar{x}{\isacharsemicolon}{\kern0pt}\ \isavar{{\isasymDelta}}\ {\isasymturnstile}\ \isavar{x}\ \isactrlbold N{\isacharsemicolon}{\kern0pt}\ \isavar{{\isasymDelta}}\ {\isasymturnstile}\ \isaconst{rga{\isachardot}{\kern0pt}gfold{\isacharunderscore}{\kern0pt}acc}\ {\isacharparenleft}{\kern0pt}\isaconst{rga{\isachardot}{\kern0pt}ndFoldM}\ \isavar{Dt}\ \isavar{NT}{\isacharparenright}{\kern0pt}\ \isavar{x}{\isacharsemicolon}{\kern0pt}\ {\isasymAnd}\isabound{{\isasymDelta}{\isacharprime}{\kern0pt}}\ \isabound{k}{\isachardot}{\kern0pt}\ {\isasymlbrakk}\isaconst{wfcW}\ \isafree{W}\ \isabound{{\isasymDelta}{\isacharprime}{\kern0pt}}{\isacharsemicolon}{\kern0pt}\ {\isasymAnd}\isabound{{\isasymphi}}{\isachardot}{\kern0pt}\ \isavar{{\isasymDelta}}\ {\isasymturnstile}\ \isabound{{\isasymphi}}\ {\isasymLongrightarrow}\ \isabound{{\isasymDelta}{\isacharprime}{\kern0pt}}\ {\isasymturnstile}\ \isabound{{\isasymphi}}{\isacharsemicolon}{\kern0pt}\ \isaconst{wft}\ \isabound{k}{\isacharsemicolon}{\kern0pt}\ \isabound{{\isasymDelta}{\isacharprime}{\kern0pt}}\ {\isasymturnstile}\ \isabound{k}\ \isactrlbold N{\isacharsemicolon}{\kern0pt}\ \isabound{{\isasymDelta}{\isacharprime}{\kern0pt}}\ {\isasymturnstile}\ \isaconst{rga{\isachardot}{\kern0pt}cmp}\ \isavar{Dt}\ \isactrlbold {\isasymcdot}\ \isaconst{rga{\isachardot}{\kern0pt}cpPair}\ {\isacharparenleft}{\kern0pt}\isaconst{rga{\isachardot}{\kern0pt}cpSnd}\ \isabound{k}{\isacharparenright}{\kern0pt}\ {\isacharparenleft}{\kern0pt}\isaconst{rga{\isachardot}{\kern0pt}cpFst}\ {\isacharparenleft}{\kern0pt}\isaconst{rga{\isachardot}{\kern0pt}cpFst}\ \isabound{k}{\isacharparenright}{\kern0pt}{\isacharparenright}{\kern0pt}\ \isactrlbold {\isasymcdot}\ \isaconst{rga{\isachardot}{\kern0pt}cpSnd}\ {\isacharparenleft}{\kern0pt}\isaconst{rga{\isachardot}{\kern0pt}cpFst}\ \isabound{k}{\isacharparenright}{\kern0pt}\ \isactrlbold {\isasymnoteq}\ \isactrlbold {\isadigit{0}}{\isacharsemicolon}{\kern0pt}\ \isabound{{\isasymDelta}{\isacharprime}{\kern0pt}}\ {\isasymturnstile}\ \isaconst{rga{\isachardot}{\kern0pt}ndAllT}\ \isavar{NT}\ {\isacharparenleft}{\kern0pt}\isaconst{rga{\isachardot}{\kern0pt}cpSnd}\ \isabound{k}{\isacharparenright}{\kern0pt}{\isacharsemicolon}{\kern0pt}\ \isabound{{\isasymDelta}{\isacharprime}{\kern0pt}}\ {\isasymturnstile}\ \isaconst{rga{\isachardot}{\kern0pt}cmp}\ {\isacharparenleft}{\kern0pt}\isaconst{rga{\isachardot}{\kern0pt}validChkD}\ \isavar{Dt}{\isacharparenright}{\kern0pt}\ \isactrlbold {\isasymcdot}\ {\isacharparenleft}{\kern0pt}\isactrlbold S\ \isabound{k}{\isacharparenright}{\kern0pt}\ \isactrlbold {\isasymcdot}\ {\isacharparenleft}{\kern0pt}\isactrlbold S\ \isabound{k}{\isacharparenright}{\kern0pt}\ \isactrlbold {\isacharequal}{\kern0pt}\ \isactrlbold n\isaconst{Suc}\ {\isadigit{0}}{\isasymrbrakk}\ {\isasymLongrightarrow}\ \isabound{{\isasymDelta}{\isacharprime}{\kern0pt}}\ {\isasymturnstile}\ \isavar{NT}\ \isactrlbold {\isasymcdot}\ \isaconst{rga{\isachardot}{\kern0pt}cpFst}\ \isabound{k}{\isasymrbrakk}\ {\isasymLongrightarrow}\ \isavar{{\isasymDelta}}\ {\isasymturnstile}\ \isaconst{rga{\isachardot}{\kern0pt}ndFoldM}\ \isavar{Dt}\ \isavar{NT}\ \isactrlbold {\isasymcdot}\ \isavar{x}}%
}%
\SNIP{Hybrids-Paper-Statements:thm:gfold-wpI-all-0}{%
\isakeywordONE{thm}\isamarkupfalse%
\ gfold{\isacharunderscore}{\kern0pt}wpI{\isacharunderscore}{\kern0pt}all%
\isanewline%
}%
\SNIP{Hybrids-Paper-Statements:thm:gfold-wpI-all-1}{%
\isa{{\isasymlbrakk}\isaconst{wfcW}\ \isafree{W}\ \isavar{{\isasymGamma}}{\isacharsemicolon}{\kern0pt}\ {\isasymAnd}\isabound{{\isasymDelta}}\ \isabound{j}{\isachardot}{\kern0pt}\ {\isasymlbrakk}\isaconst{wfcW}\ \isafree{W}\ \isabound{{\isasymDelta}}{\isacharsemicolon}{\kern0pt}\ {\isasymAnd}\isabound{{\isasymphi}}{\isachardot}{\kern0pt}\ \isavar{{\isasymGamma}}\ {\isasymturnstile}\ \isabound{{\isasymphi}}\ {\isasymLongrightarrow}\ \isabound{{\isasymDelta}}\ {\isasymturnstile}\ \isabound{{\isasymphi}}{\isacharsemicolon}{\kern0pt}\ \isaconst{wft}\ \isabound{j}{\isacharsemicolon}{\kern0pt}\ \isabound{{\isasymDelta}}\ {\isasymturnstile}\ \isabound{j}\ \isactrlbold N{\isasymrbrakk}\ {\isasymLongrightarrow}\ \isabound{{\isasymDelta}}\ {\isasymturnstile}\ \isaconst{bsub}\ \isabound{j}\ \isavar{b}{\isasymrbrakk}\ {\isasymLongrightarrow}\ \isavar{{\isasymGamma}}\ {\isasymturnstile}\ \isactrlbold A\ \isactrlbold {\isasymcdot}\ {\isacharparenleft}{\kern0pt}\isactrlbold {\isasymlambda}\isavar{b}{\isacharparenright}{\kern0pt}}%
}%
\SNIP{Hybrids-Paper-Statements:thm:ir-allI-open+3-0}{%
\isakeywordONE{thm}\isamarkupfalse%
\ ir{\isacharunderscore}{\kern0pt}allI{\isacharunderscore}{\kern0pt}open%
\isanewline%
}%
\SNIP{Hybrids-Paper-Statements:thm:ir-allI-open+3-1}{%
\isa{\isactrlbold v\isactrlsub {\isadigit{0}}\ \isactrlbold N\ {\isasymtriangleright}\ {\isasymupharpoonleft}\isavar{{\isasymGamma}}\ {\isasymturnstile}\ \isavar{c}\ {\isasymLongrightarrow}\ \isavar{{\isasymGamma}}\ {\isasymturnstile}\ \isactrlbold A\ \isactrlbold {\isasymcdot}\ {\isacharparenleft}{\kern0pt}\isactrlbold {\isasymlambda}\isavar{c}{\isacharparenright}{\kern0pt}}%
}%
\SNIP{Hybrids-Paper-Statements:thm:ir-univE+2-0}{%
\isakeywordONE{thm}\isamarkupfalse%
\ ir{\isacharunderscore}{\kern0pt}univE%
\isanewline%
}%
\SNIP{Hybrids-Paper-Statements:thm:ir-univE+2-1}{%
\isa{{\isasymlbrakk}\isavar{{\isasymGamma}}\ {\isasymturnstile}\ \isactrlbold A\ \isactrlbold {\isasymcdot}\ {\isacharparenleft}{\kern0pt}\isactrlbold {\isasymlambda}\isavar{b}{\isacharparenright}{\kern0pt}{\isacharsemicolon}{\kern0pt}\ \isavar{{\isasymGamma}}\ {\isasymturnstile}\ \isavar{j}\ \isactrlbold N{\isasymrbrakk}\ {\isasymLongrightarrow}\ \isavar{{\isasymGamma}}\ {\isasymturnstile}\ \isaconst{bsub}\ \isavar{j}\ \isavar{b}}%
}%
\SNIP{Hybrids-Paper-Statements:thm:rp-allI+2-0}{%
\isakeywordONE{thm}\isamarkupfalse%
\ rp{\isacharunderscore}{\kern0pt}allI%
\isanewline%
}%
\SNIP{Hybrids-Paper-Statements:thm:rp-allI+2-1}{%
\isa{{\isasymlbrakk}\isaconst{wfcW}\ \isafree{W}\ \isavar{{\isasymDelta}}{\isacharsemicolon}{\kern0pt}\ {\isasymAnd}\isabound{j}{\isachardot}{\kern0pt}\ {\isasymnot}\ \isaconst{free}\ \isabound{j}\ \isavar{{\isasymDelta}}\ {\isasymLongrightarrow}\ \isaconst{trmVar}\ \isabound{j}\ \isactrlbold N\ {\isasymtriangleright}\ \isavar{{\isasymDelta}}\ {\isasymturnstile}\ \isaconst{bsub}\ {\isacharparenleft}{\kern0pt}\isaconst{trmVar}\ \isabound{j}{\isacharparenright}{\kern0pt}\ \isavar{b}{\isasymrbrakk}\ {\isasymLongrightarrow}\ \isavar{{\isasymDelta}}\ {\isasymturnstile}\ \isactrlbold A\ \isactrlbold {\isasymcdot}\ {\isacharparenleft}{\kern0pt}\isactrlbold {\isasymlambda}\isavar{b}{\isacharparenright}{\kern0pt}}%
}%
\SNIP{Hybrids-Paper-Statements:thm:wpI-all+2-0}{%
\isakeywordONE{thm}\isamarkupfalse%
\ wpI{\isacharunderscore}{\kern0pt}all%
\isanewline%
}%
\SNIP{Hybrids-Paper-Statements:thm:wpI-all+2-1}{%
\isa{{\isasymlbrakk}\isaconst{wfcW}\ \isafree{W}\ \isavar{{\isasymGamma}}{\isacharsemicolon}{\kern0pt}\ {\isasymAnd}\isabound{{\isasymDelta}}\ \isabound{j}{\isachardot}{\kern0pt}\ {\isasymlbrakk}\isaconst{wfcW}\ \isafree{W}\ \isabound{{\isasymDelta}}{\isacharsemicolon}{\kern0pt}\ {\isasymAnd}\isabound{{\isasymphi}}{\isachardot}{\kern0pt}\ \isavar{{\isasymGamma}}\ {\isasymturnstile}\ \isabound{{\isasymphi}}\ {\isasymLongrightarrow}\ \isabound{{\isasymDelta}}\ {\isasymturnstile}\ \isabound{{\isasymphi}}{\isacharsemicolon}{\kern0pt}\ \isabound{{\isasymDelta}}\ {\isasymturnstile}\ \isabound{j}\ \isactrlbold N{\isasymrbrakk}\ {\isasymLongrightarrow}\ \isabound{{\isasymDelta}}\ {\isasymturnstile}\ \isaconst{bsub}\ \isabound{j}\ \isavar{b}{\isasymrbrakk}\ {\isasymLongrightarrow}\ \isavar{{\isasymGamma}}\ {\isasymturnstile}\ \isactrlbold A\ \isactrlbold {\isasymcdot}\ {\isacharparenleft}{\kern0pt}\isactrlbold {\isasymlambda}\isavar{b}{\isacharparenright}{\kern0pt}}%
}%
\SNIP{Hybrids-Paper-Statements:context:gfold-calc-0}{%
\isakeywordONE{context}\isamarkupfalse%
\ gfold{\isacharunderscore}{\kern0pt}calc%
}%
\SNIP{Hybrids-Paper-Statements:thm:gfold-con-0}{%
\isakeywordONE{thm}\isamarkupfalse%
\ gfold{\isacharunderscore}{\kern0pt}con%
\isanewline%
}%
\SNIP{Hybrids-Paper-Statements:thm:gfold-con-1}{%
\isa{{\isasymlbrakk}\isaconst{Syntax{\isacharunderscore}{\kern0pt}Term{\isachardot}{\kern0pt}closed}\ \isavar{NT}{\isacharsemicolon}{\kern0pt}\ \isafree{W}\ \isavar{NT}{\isacharsemicolon}{\kern0pt}\ \isaconst{wfcW}\ \isafree{W}\ \isavar{Gk}{\isacharsemicolon}{\kern0pt}\ {\isasymAnd}\isabound{{\isasymphi}}{\isachardot}{\kern0pt}\ \isabound{{\isasymphi}}\ {\isacharbar}{\kern0pt}{\isasymin}{\isacharbar}{\kern0pt}\ \isavar{Gk}\ {\isasymLongrightarrow}\ \isaconst{Syntax{\isacharunderscore}{\kern0pt}Term{\isachardot}{\kern0pt}closed}\ \isabound{{\isasymphi}}{\isacharsemicolon}{\kern0pt}\ {\isasymAnd}\isabound{E}{\isachardot}{\kern0pt}\ \isabound{E}\ {\isasymin}\ \isaconst{set}\ \isavar{Es}\ {\isasymLongrightarrow}\ \isaconst{gfold{\isacharunderscore}{\kern0pt}snd}\ \isavar{Gk}\ \isavar{NT}\ {\isacharparenleft}{\kern0pt}\isaconst{rga{\isachardot}{\kern0pt}drvChkIdxG}\ \isavar{Es}{\isacharparenright}{\kern0pt}\ \isabound{E}{\isacharsemicolon}{\kern0pt}\ \isaconst{Syntax{\isacharunderscore}{\kern0pt}Term{\isachardot}{\kern0pt}closed}\ \isavar{bad}{\isacharsemicolon}{\kern0pt}\ \isaconst{wft}\ \isavar{bad}{\isacharsemicolon}{\kern0pt}\ {\isasymemptyset}\ {\isasymturnstile}\ \isavar{bad}\ \isactrlbold N{\isacharsemicolon}{\kern0pt}\ {\isasymAnd}\isabound{{\isasymTheta}}\ \isabound{j}{\isachardot}{\kern0pt}\ {\isasymlbrakk}\isaconst{wfcW}\ \isafree{W}\ \isabound{{\isasymTheta}}{\isacharsemicolon}{\kern0pt}\ {\isasymAnd}\isabound{{\isasymphi}}{\isachardot}{\kern0pt}\ \isavar{Gk}\ {\isasymturnstile}\ \isabound{{\isasymphi}}\ {\isasymLongrightarrow}\ \isabound{{\isasymTheta}}\ {\isasymturnstile}\ \isabound{{\isasymphi}}{\isacharsemicolon}{\kern0pt}\ \isaconst{wft}\ \isabound{j}{\isacharsemicolon}{\kern0pt}\ \isabound{{\isasymTheta}}\ {\isasymturnstile}\ \isabound{j}\ \isactrlbold N{\isacharsemicolon}{\kern0pt}\ \isabound{{\isasymTheta}}\ {\isasymturnstile}\ \isaconst{rga{\isachardot}{\kern0pt}cmp}\ \isaconst{rga{\isachardot}{\kern0pt}length{\isacharunderscore}{\kern0pt}encIdx}\ \isactrlbold {\isasymcdot}\ \isaconst{rga{\isachardot}{\kern0pt}cpFst}\ \isabound{j}\ \isactrlbold {\isasymcdot}\ \isaconst{rga{\isachardot}{\kern0pt}cpFst}\ \isabound{j}\ \isactrlbold {\isacharequal}{\kern0pt}\ \isactrlbold {\isadigit{0}}{\isacharsemicolon}{\kern0pt}\ \isabound{{\isasymTheta}}\ {\isasymturnstile}\ \isaconst{rga{\isachardot}{\kern0pt}cpSnd}\ \isabound{j}\ \isactrlbold {\isacharequal}{\kern0pt}\ \isavar{bad}{\isacharsemicolon}{\kern0pt}\ \isabound{{\isasymTheta}}\ {\isasymturnstile}\ \isavar{NT}\ \isactrlbold {\isasymcdot}\ \isabound{j}{\isasymrbrakk}\ {\isasymLongrightarrow}\ \isabound{{\isasymTheta}}\ {\isasymturnstile}\ \isactrlbold S\ \isactrlbold {\isadigit{0}}\ \isactrlbold {\isacharequal}{\kern0pt}\ \isactrlbold {\isadigit{0}}{\isasymrbrakk}\ {\isasymLongrightarrow}\ \isavar{Gk}\ {\isasymturnstile}\ \isaconst{rga{\isachardot}{\kern0pt}ConOf}\ {\isacharparenleft}{\kern0pt}\isaconst{rga{\isachardot}{\kern0pt}iChkD}\ {\isacharparenleft}{\kern0pt}\isaconst{rga{\isachardot}{\kern0pt}drvChkIdxG}\ \isavar{Es}{\isacharparenright}{\kern0pt}{\isacharparenright}{\kern0pt}\ \isavar{bad}}%
}%
\SNIP{Hybrids-Paper-Statements:thm:gfold-cov-0}{%
\isakeywordONE{thm}\isamarkupfalse%
\ gfold{\isacharunderscore}{\kern0pt}cov%
\isanewline%
}%
\SNIP{Hybrids-Paper-Statements:thm:gfold-cov-1}{%
\isa{{\isasymlbrakk}\isaconst{Syntax{\isacharunderscore}{\kern0pt}Term{\isachardot}{\kern0pt}closed}\ \isavar{m}{\isacharsemicolon}{\kern0pt}\ \isafree{W}\ \isavar{m}{\isacharsemicolon}{\kern0pt}\ \isaconst{wfcW}\ \isafree{W}\ \isavar{{\isasymGamma}{\isadigit{0}}{\isachardot}{\kern0pt}{\isadigit{0}}}{\isacharsemicolon}{\kern0pt}\ \isavar{{\isasymGamma}{\isadigit{0}}{\isachardot}{\kern0pt}{\isadigit{0}}}\ {\isasymturnstile}\ \isavar{a}\ \isactrlbold N{\isacharsemicolon}{\kern0pt}\ \isaconst{wft}\ \isavar{a}{\isacharsemicolon}{\kern0pt}\ {\isasymAnd}\isabound{{\isasymDelta}}\ \isabound{x}{\isachardot}{\kern0pt}\ {\isasymlbrakk}\isaconst{wfcW}\ \isafree{W}\ \isabound{{\isasymDelta}}{\isacharsemicolon}{\kern0pt}\ {\isasymAnd}\isabound{{\isasymphi}}{\isachardot}{\kern0pt}\ \isavar{{\isasymGamma}{\isadigit{0}}{\isachardot}{\kern0pt}{\isadigit{0}}}\ {\isasymturnstile}\ \isabound{{\isasymphi}}\ {\isasymLongrightarrow}\ \isabound{{\isasymDelta}}\ {\isasymturnstile}\ \isabound{{\isasymphi}}{\isacharsemicolon}{\kern0pt}\ \isaconst{wft}\ \isabound{x}{\isacharsemicolon}{\kern0pt}\ \isabound{{\isasymDelta}}\ {\isasymturnstile}\ \isabound{x}\ \isactrlbold N{\isacharsemicolon}{\kern0pt}\ \isabound{{\isasymDelta}}\ {\isasymturnstile}\ \isaconst{rga{\isachardot}{\kern0pt}gfold{\isacharunderscore}{\kern0pt}acc}\ \isavar{m}\ \isabound{x}{\isasymrbrakk}\ {\isasymLongrightarrow}\ \isabound{{\isasymDelta}}\ {\isasymturnstile}\ \isavar{m}\ \isactrlbold {\isasymcdot}\ \isabound{x}{\isasymrbrakk}\ {\isasymLongrightarrow}\ \isavar{{\isasymGamma}{\isadigit{0}}{\isachardot}{\kern0pt}{\isadigit{0}}}\ {\isasymturnstile}\ \isavar{m}\ \isactrlbold {\isasymcdot}\ \isavar{a}}%
}%
\SNIP{Hybrids-Paper-Statements:thm:gfold-fold-0}{%
\isakeywordONE{thm}\isamarkupfalse%
\ gfold{\isacharunderscore}{\kern0pt}fold%
\isanewline%
}%
\SNIP{Hybrids-Paper-Statements:thm:gfold-fold-1}{%
\isa{{\isasymlbrakk}\isaconst{Syntax{\isacharunderscore}{\kern0pt}Term{\isachardot}{\kern0pt}closed}\ \isavar{NT}{\isacharsemicolon}{\kern0pt}\ \isafree{W}\ \isavar{NT}{\isacharsemicolon}{\kern0pt}\ \isaconst{wfcW}\ \isafree{W}\ \isavar{Gk}{\isacharsemicolon}{\kern0pt}\ {\isasymAnd}\isabound{{\isasymphi}}{\isachardot}{\kern0pt}\ \isabound{{\isasymphi}}\ {\isacharbar}{\kern0pt}{\isasymin}{\isacharbar}{\kern0pt}\ \isavar{Gk}\ {\isasymLongrightarrow}\ \isaconst{Syntax{\isacharunderscore}{\kern0pt}Term{\isachardot}{\kern0pt}closed}\ \isabound{{\isasymphi}}{\isacharsemicolon}{\kern0pt}\ \isaconst{gfold{\isacharunderscore}{\kern0pt}snd}\ \isavar{Gk}\ \isavar{NT}\ \isavar{Dt}\ \isavar{Dt}{\isasymrbrakk}\ {\isasymLongrightarrow}\ \isavar{Gk}\ {\isasymturnstile}\ \isactrlbold A\ \isactrlbold {\isasymcdot}\ \isaconst{rga{\isachardot}{\kern0pt}ndFoldM}\ \isavar{Dt}\ \isavar{NT}}%
}%
\SNIP{Hybrids-Paper-Statements:context:gi-0}{%
\isakeywordONE{context}\isamarkupfalse%
\ gi%
}%
\SNIP{Hybrids-Paper-Statements:thm:gi-contra-0}{%
\isakeywordONE{thm}\isamarkupfalse%
\ gi{\isacharunderscore}{\kern0pt}contra%
\isanewline%
}%
\SNIP{Hybrids-Paper-Statements:thm:gi-contra-1}{%
\isa{{\isasymlbrakk}{\isasymemptyset}\ {\isasymturnstile}\ \isavar{a}{\isacharsemicolon}{\kern0pt}\ {\isasymemptyset}\ {\isasymturnstile}\ \isactrlbold {\isasymnot}\isavar{a}{\isasymrbrakk}\ {\isasymLongrightarrow}\ \isaconst{False}}%
}%
\SNIP{Hybrids-Paper-Statements:thm:gi-halting-undecided-0}{%
\isakeywordONE{thm}\isamarkupfalse%
\ gi{\isacharunderscore}{\kern0pt}halting{\isacharunderscore}{\kern0pt}undecided%
\isanewline%
}%
\SNIP{Hybrids-Paper-Statements:thm:gi-halting-undecided-1}{%
\isa{{\isasymexists}\isabound{x}{\isachardot}{\kern0pt}\ \isabound{x}\ {\isasymin}\ {\isacharminus}{\kern0pt}\ \isaconst{diagK}\ {\isasymand}\ {\isasymnot}\ {\isasymemptyset}\ {\isasymturnstile}\ \isactrlbold A\ \isactrlbold {\isasymcdot}\ \isaconst{rga{\isachardot}{\kern0pt}ofam}\ \isabound{x}\ \isactrlbold B}%
}%
\SNIP{Hybrids-Paper-Statements:thm:gi-ouniv-sound-0}{%
\isakeywordONE{thm}\isamarkupfalse%
\ gi{\isacharunderscore}{\kern0pt}ouniv{\isacharunderscore}{\kern0pt}sound%
\isanewline%
}%
\SNIP{Hybrids-Paper-Statements:thm:gi-ouniv-sound-1}{%
\isa{{\isasymemptyset}\ {\isasymturnstile}\ \isaconst{rga{\isachardot}{\kern0pt}ouniv}\ \isavar{x}\ {\isasymLongrightarrow}\ \isavar{x}\ {\isasymin}\ {\isacharminus}{\kern0pt}\ \isaconst{diagK}}%
}%
\SNIP{Hybrids-Paper-Statements:thm:pg-iga-embed-0}{%
\isakeywordONE{thm}\isamarkupfalse%
\ pg{\isacharunderscore}{\kern0pt}iga{\isacharunderscore}{\kern0pt}embed%
\isanewline%
}%
\SNIP{Hybrids-Paper-Statements:thm:pg-iga-embed-1}{%
\isa{\isaconst{prf{\isacharunderscore}{\kern0pt}derives{\isachardot}{\kern0pt}entails}\ \isaconst{rga{\isachardot}{\kern0pt}derives}\ \isavar{H}\ \isavar{c}\ {\isasymLongrightarrow}\ \isavar{H}\ {\isasymturnstile}\ \isavar{c}}%
}%
\SNIP{Hybrids-Paper-Statements:thm:ir-allE+4-0}{%
\isakeywordONE{thm}\isamarkupfalse%
\ ir{\isacharunderscore}{\kern0pt}allE%
\isanewline%
}%
\SNIP{Hybrids-Paper-Statements:thm:ir-allE+4-1}{%
\isa{{\isasymlbrakk}\isavar{{\isasymGamma}}\ {\isasymturnstile}\ \isactrlbold A\ \isactrlbold {\isasymcdot}\ \isavar{f}{\isacharsemicolon}{\kern0pt}\ \isavar{{\isasymGamma}}\ {\isasymturnstile}\ \isavar{a}\ \isactrlbold N{\isasymrbrakk}\ {\isasymLongrightarrow}\ \isavar{{\isasymGamma}}\ {\isasymturnstile}\ \isavar{f}\ \isactrlbold {\isasymcdot}\ \isavar{a}}%
}%
\SNIP{Hybrids-Paper-Statements:thm:ir-allI+4-0}{%
\isakeywordONE{thm}\isamarkupfalse%
\ ir{\isacharunderscore}{\kern0pt}allI%
\isanewline%
}%
\SNIP{Hybrids-Paper-Statements:thm:ir-allI+4-1}{%
\isa{\isactrlbold v\isactrlsub {\isadigit{0}}\ \isactrlbold N\ {\isasymtriangleright}\ {\isasymupharpoonleft}\isavar{{\isasymGamma}}\ {\isasymturnstile}\ {\isacharparenleft}{\kern0pt}{\isasymupharpoonleft}\isavar{f}{\isacharparenright}{\kern0pt}\ \isactrlbold {\isasymcdot}\ \isactrlbold v\isactrlsub {\isadigit{0}}\ {\isasymLongrightarrow}\ \isavar{{\isasymGamma}}\ {\isasymturnstile}\ \isactrlbold A\ \isactrlbold {\isasymcdot}\ \isavar{f}}%
}%
\SNIP{Hybrids-Paper-Statements:thm:ir-allI-open+4-0}{%
\isakeywordONE{thm}\isamarkupfalse%
\ ir{\isacharunderscore}{\kern0pt}allI{\isacharunderscore}{\kern0pt}open%
\isanewline%
}%
\SNIP{Hybrids-Paper-Statements:thm:ir-allI-open+4-1}{%
\isa{\isactrlbold v\isactrlsub {\isadigit{0}}\ \isactrlbold N\ {\isasymtriangleright}\ {\isasymupharpoonleft}\isavar{{\isasymGamma}}\ {\isasymturnstile}\ \isavar{c}\ {\isasymLongrightarrow}\ \isavar{{\isasymGamma}}\ {\isasymturnstile}\ \isactrlbold A\ \isactrlbold {\isasymcdot}\ {\isacharparenleft}{\kern0pt}\isactrlbold {\isasymlambda}\isavar{c}{\isacharparenright}{\kern0pt}}%
}%
\SNIP{Hybrids-Paper-Statements:thm:ir-conv+4-0}{%
\isakeywordONE{thm}\isamarkupfalse%
\ ir{\isacharunderscore}{\kern0pt}conv%
\isanewline%
}%
\SNIP{Hybrids-Paper-Statements:thm:ir-conv+4-1}{%
\isa{{\isasymlbrakk}\isavar{{\isasymGamma}}\ {\isasymturnstile}\ \isavar{c{\isacharprime}{\kern0pt}}{\isacharsemicolon}{\kern0pt}\ \isaconst{hstep}\ \isavar{c}\ \isavar{c{\isacharprime}{\kern0pt}}{\isasymrbrakk}\ {\isasymLongrightarrow}\ \isavar{{\isasymGamma}}\ {\isasymturnstile}\ \isavar{c}}%
}%
\SNIP{Hybrids-Paper-Statements:thm:ir-convE+4-0}{%
\isakeywordONE{thm}\isamarkupfalse%
\ ir{\isacharunderscore}{\kern0pt}convE%
\isanewline%
}%
\SNIP{Hybrids-Paper-Statements:thm:ir-convE+4-1}{%
\isa{{\isasymlbrakk}\isavar{{\isasymGamma}}\ {\isasymturnstile}\ \isavar{c}{\isacharsemicolon}{\kern0pt}\ \isaconst{hstep}\ \isavar{c}\ \isavar{c{\isacharprime}{\kern0pt}}{\isasymrbrakk}\ {\isasymLongrightarrow}\ \isavar{{\isasymGamma}}\ {\isasymturnstile}\ \isavar{c{\isacharprime}{\kern0pt}}}%
}%
\SNIP{Hybrids-Paper-Statements:thm:ir-cut+4-0}{%
\isakeywordONE{thm}\isamarkupfalse%
\ ir{\isacharunderscore}{\kern0pt}cut%
\isanewline%
}%
\SNIP{Hybrids-Paper-Statements:thm:ir-cut+4-1}{%
\isa{{\isasymlbrakk}\isavar{{\isasymGamma}}\ {\isasymturnstile}\ \isavar{a}{\isacharsemicolon}{\kern0pt}\ \isavar{a}\ {\isasymtriangleright}\ \isavar{{\isasymGamma}}\ {\isasymturnstile}\ \isavar{c}{\isasymrbrakk}\ {\isasymLongrightarrow}\ \isavar{{\isasymGamma}}\ {\isasymturnstile}\ \isavar{c}}%
}%
\SNIP{Hybrids-Paper-Statements:thm:ir-disjE1+4-0}{%
\isakeywordONE{thm}\isamarkupfalse%
\ ir{\isacharunderscore}{\kern0pt}disjE{\isadigit{1}}%
\isanewline%
}%
\SNIP{Hybrids-Paper-Statements:thm:ir-disjE1+4-1}{%
\isa{{\isasymlbrakk}\isavar{{\isasymGamma}}\ {\isasymturnstile}\ \isavar{a}\ \isactrlbold {\isasymor}\ \isavar{b}{\isacharsemicolon}{\kern0pt}\ \isavar{a}\ {\isasymtriangleright}\ \isavar{{\isasymGamma}}\ {\isasymturnstile}\ \isavar{c}{\isacharsemicolon}{\kern0pt}\ \isavar{b}\ {\isasymtriangleright}\ \isavar{{\isasymGamma}}\ {\isasymturnstile}\ \isavar{c}{\isasymrbrakk}\ {\isasymLongrightarrow}\ \isavar{{\isasymGamma}}\ {\isasymturnstile}\ \isavar{c}}%
}%
\SNIP{Hybrids-Paper-Statements:thm:ir-disjI1+4-0}{%
\isakeywordONE{thm}\isamarkupfalse%
\ ir{\isacharunderscore}{\kern0pt}disjI{\isadigit{1}}%
\isanewline%
}%
\SNIP{Hybrids-Paper-Statements:thm:ir-disjI1+4-1}{%
\isa{{\isasymlbrakk}\isavar{{\isasymGamma}}\ {\isasymturnstile}\ \isavar{a}{\isacharsemicolon}{\kern0pt}\ \isaconst{wft}\ \isavar{b}{\isasymrbrakk}\ {\isasymLongrightarrow}\ \isavar{{\isasymGamma}}\ {\isasymturnstile}\ \isavar{a}\ \isactrlbold {\isasymor}\ \isavar{b}}%
}%
\SNIP{Hybrids-Paper-Statements:thm:ir-disjI2+4-0}{%
\isakeywordONE{thm}\isamarkupfalse%
\ ir{\isacharunderscore}{\kern0pt}disjI{\isadigit{2}}%
\isanewline%
}%
\SNIP{Hybrids-Paper-Statements:thm:ir-disjI2+4-1}{%
\isa{{\isasymlbrakk}\isavar{{\isasymGamma}}\ {\isasymturnstile}\ \isavar{b}{\isacharsemicolon}{\kern0pt}\ \isaconst{wft}\ \isavar{a}{\isasymrbrakk}\ {\isasymLongrightarrow}\ \isavar{{\isasymGamma}}\ {\isasymturnstile}\ \isavar{a}\ \isactrlbold {\isasymor}\ \isavar{b}}%
}%
\SNIP{Hybrids-Paper-Statements:thm:ir-hyp+4-0}{%
\isakeywordONE{thm}\isamarkupfalse%
\ ir{\isacharunderscore}{\kern0pt}hyp%
\isanewline%
}%
\SNIP{Hybrids-Paper-Statements:thm:ir-hyp+4-1}{%
\isa{\isaconst{wft}\ \isavar{c}\ {\isasymLongrightarrow}\ \isavar{c}\ {\isasymtriangleright}\ \isavar{{\isasymGamma}}\ {\isasymturnstile}\ \isavar{c}}%
}%
\SNIP{Hybrids-Paper-Statements:thm:ir-negE+4-0}{%
\isakeywordONE{thm}\isamarkupfalse%
\ ir{\isacharunderscore}{\kern0pt}negE%
\isanewline%
}%
\SNIP{Hybrids-Paper-Statements:thm:ir-negE+4-1}{%
\isa{{\isasymlbrakk}\isavar{{\isasymGamma}}\ {\isasymturnstile}\ \isactrlbold {\isasymnot}\isavar{a}{\isacharsemicolon}{\kern0pt}\ \isavar{{\isasymGamma}}\ {\isasymturnstile}\ \isavar{a}{\isacharsemicolon}{\kern0pt}\ \isaconst{wft}\ \isavar{c}{\isasymrbrakk}\ {\isasymLongrightarrow}\ \isavar{{\isasymGamma}}\ {\isasymturnstile}\ \isavar{c}}%
}%
\SNIP{Hybrids-Paper-Statements:thm:ir-sub1+4-0}{%
\isakeywordONE{thm}\isamarkupfalse%
\ ir{\isacharunderscore}{\kern0pt}sub{\isadigit{1}}%
\isanewline%
}%
\SNIP{Hybrids-Paper-Statements:thm:ir-sub1+4-1}{%
\isa{{\isasymlbrakk}\isavar{{\isasymGamma}}\ {\isasymturnstile}\ \isavar{c}{\isacharsemicolon}{\kern0pt}\ \isaconst{wfc}\ \isavar{{\isasymGamma}}{\isacharsemicolon}{\kern0pt}\ \isaconst{wft}\ \isavar{s}{\isasymrbrakk}\ {\isasymLongrightarrow}\ {\isacharbrackleft}{\kern0pt}\isavar{v}{\isasymZpinj}\isavar{s}{\isacharbrackright}{\kern0pt}\isavar{{\isasymGamma}}\ {\isasymturnstile}\ {\isacharbrackleft}{\kern0pt}\isavar{v}{\isasymZpinj}\isavar{s}{\isacharbrackright}{\kern0pt}\isavar{c}}%
}%
\SNIP{Hybrids-Paper-Statements:thm:ir-subf+4-0}{%
\isakeywordONE{thm}\isamarkupfalse%
\ ir{\isacharunderscore}{\kern0pt}subf%
\isanewline%
}%
\SNIP{Hybrids-Paper-Statements:thm:ir-subf+4-1}{%
\isa{{\isasymlbrakk}\isavar{{\isasymGamma}}\ {\isasymturnstile}\ \isavar{c}{\isacharsemicolon}{\kern0pt}\ \isaconst{wfc}\ \isavar{{\isasymGamma}}{\isacharsemicolon}{\kern0pt}\ {\isasymAnd}\isabound{v}{\isachardot}{\kern0pt}\ \isaconst{wft}\ {\isacharparenleft}{\kern0pt}\isavar{{\isasymsigma}}\ \isabound{v}{\isacharparenright}{\kern0pt}{\isasymrbrakk}\ {\isasymLongrightarrow}\ {\isacharparenleft}{\kern0pt}{\isasymdownharpoonleft}{\isacharparenright}{\kern0pt}\ \isavar{{\isasymsigma}}\ {\isacharbar}{\kern0pt}{\isacharbackquote}{\kern0pt}{\isacharbar}{\kern0pt}\ \isavar{{\isasymGamma}}\ {\isasymturnstile}\ \isavar{{\isasymsigma}}\ {\isasymdownharpoonleft}\ \isavar{c}}%
}%
\SNIP{Hybrids-Paper-Statements:thm:ir-univE+3-0}{%
\isakeywordONE{thm}\isamarkupfalse%
\ ir{\isacharunderscore}{\kern0pt}univE%
\isanewline%
}%
\SNIP{Hybrids-Paper-Statements:thm:ir-univE+3-1}{%
\isa{{\isasymlbrakk}\isavar{{\isasymGamma}}\ {\isasymturnstile}\ \isactrlbold A\ \isactrlbold {\isasymcdot}\ {\isacharparenleft}{\kern0pt}\isactrlbold {\isasymlambda}\isavar{b}{\isacharparenright}{\kern0pt}{\isacharsemicolon}{\kern0pt}\ \isavar{{\isasymGamma}}\ {\isasymturnstile}\ \isavar{j}\ \isactrlbold N{\isasymrbrakk}\ {\isasymLongrightarrow}\ \isavar{{\isasymGamma}}\ {\isasymturnstile}\ \isaconst{bsub}\ \isavar{j}\ \isavar{b}}%
}%
\SNIP{Hybrids-Paper-Statements:thm:ir-weaken0+3-0}{%
\isakeywordONE{thm}\isamarkupfalse%
\ ir{\isacharunderscore}{\kern0pt}weaken{\isadigit{0}}%
\isanewline%
}%
\SNIP{Hybrids-Paper-Statements:thm:ir-weaken0+3-1}{%
\isa{{\isasymemptyset}\ {\isasymturnstile}\ \isavar{c}\ {\isasymLongrightarrow}\ \isavar{{\isasymGamma}}\ {\isasymturnstile}\ \isavar{c}}%
}%
\SNIP{Hybrids-Paper-Statements:thm:omega-sound+1-0}{%
\isakeywordONE{thm}\isamarkupfalse%
\ omega{\isacharunderscore}{\kern0pt}sound%
\isanewline%
}%
\SNIP{Hybrids-Paper-Statements:thm:omega-sound+1-1}{%
\isa{{\isasymlbrakk}\isavar{{\isasymGamma}}\ {\isasymturnstile}\ \isavar{c}{\isacharsemicolon}{\kern0pt}\ \isaconst{wfc}\ \isavar{{\isasymGamma}}{\isacharsemicolon}{\kern0pt}\ {\isasymAnd}\isabound{g}{\isachardot}{\kern0pt}\ \isabound{g}\ {\isacharbar}{\kern0pt}{\isasymin}{\isacharbar}{\kern0pt}\ \isavar{{\isasymGamma}}\ {\isasymLongrightarrow}\ \isaconst{rga{\isachardot}{\kern0pt}omv}\ \isabound{g}\ {\isasymlbrace}\isaconst{True}{\isasymrbrace}{\isasymrbrakk}\ {\isasymLongrightarrow}\ \isaconst{rga{\isachardot}{\kern0pt}omv}\ \isavar{c}\ {\isasymlbrace}\isaconst{True}{\isasymrbrace}}%
}%
\SNIP{Hybrids-Paper-Statements:thm:rp-allI+3-0}{%
\isakeywordONE{thm}\isamarkupfalse%
\ rp{\isacharunderscore}{\kern0pt}allI%
\isanewline%
}%
\SNIP{Hybrids-Paper-Statements:thm:rp-allI+3-1}{%
\isa{{\isasymlbrakk}\isaconst{wfc}\ \isavar{{\isasymDelta}}{\isacharsemicolon}{\kern0pt}\ {\isasymAnd}\isabound{j}{\isachardot}{\kern0pt}\ {\isasymnot}\ \isaconst{free}\ \isabound{j}\ \isavar{{\isasymDelta}}\ {\isasymLongrightarrow}\ \isaconst{trmVar}\ \isabound{j}\ \isactrlbold N\ {\isasymtriangleright}\ \isavar{{\isasymDelta}}\ {\isasymturnstile}\ \isaconst{bsub}\ {\isacharparenleft}{\kern0pt}\isaconst{trmVar}\ \isabound{j}{\isacharparenright}{\kern0pt}\ \isavar{b}{\isasymrbrakk}\ {\isasymLongrightarrow}\ \isavar{{\isasymDelta}}\ {\isasymturnstile}\ \isactrlbold A\ \isactrlbold {\isasymcdot}\ {\isacharparenleft}{\kern0pt}\isactrlbold {\isasymlambda}\isavar{b}{\isacharparenright}{\kern0pt}}%
}%
\SNIP{Hybrids-Paper-Statements:thm:wpI-all+3-0}{%
\isakeywordONE{thm}\isamarkupfalse%
\ wpI{\isacharunderscore}{\kern0pt}all%
\isanewline%
}%
\SNIP{Hybrids-Paper-Statements:thm:wpI-all+3-1}{%
\isa{{\isasymlbrakk}\isaconst{wfc}\ \isavar{{\isasymGamma}}{\isacharsemicolon}{\kern0pt}\ {\isasymAnd}\isabound{{\isasymDelta}}\ \isabound{j}{\isachardot}{\kern0pt}\ {\isasymlbrakk}\isaconst{wfc}\ \isabound{{\isasymDelta}}{\isacharsemicolon}{\kern0pt}\ {\isasymAnd}\isabound{{\isasymphi}}{\isachardot}{\kern0pt}\ \isavar{{\isasymGamma}}\ {\isasymturnstile}\ \isabound{{\isasymphi}}\ {\isasymLongrightarrow}\ \isabound{{\isasymDelta}}\ {\isasymturnstile}\ \isabound{{\isasymphi}}{\isacharsemicolon}{\kern0pt}\ \isabound{{\isasymDelta}}\ {\isasymturnstile}\ \isabound{j}\ \isactrlbold N{\isasymrbrakk}\ {\isasymLongrightarrow}\ \isabound{{\isasymDelta}}\ {\isasymturnstile}\ \isaconst{bsub}\ \isabound{j}\ \isavar{b}{\isasymrbrakk}\ {\isasymLongrightarrow}\ \isavar{{\isasymGamma}}\ {\isasymturnstile}\ \isactrlbold A\ \isactrlbold {\isasymcdot}\ {\isacharparenleft}{\kern0pt}\isactrlbold {\isasymlambda}\isavar{b}{\isacharparenright}{\kern0pt}}%
}%
\SNIP{Hybrids-Paper-Statements:context:gma-host+2-0}{%
\isakeywordONE{context}\isamarkupfalse%
\ gma{\isacharunderscore}{\kern0pt}host%
}%
\SNIP{Hybrids-Paper-Statements:thm:gma-allqTI-0}{%
\isakeywordONE{thm}\isamarkupfalse%
\ gma{\isacharunderscore}{\kern0pt}allqTI%
\isanewline%
}%
\SNIP{Hybrids-Paper-Statements:thm:gma-allqTI-1}{%
\isa{\isactrlbold v\isactrlsub {\isadigit{0}}\ \isactrlbold N\ {\isasymtriangleright}\ {\isasymupharpoonleft}\isavar{{\isasymGamma}}\ {\isasymturnstile}\ \isavar{b}\ \isactrlbold B\ {\isasymLongrightarrow}\ \isavar{{\isasymGamma}}\ {\isasymturnstile}\ \isaconst{allq}\ \isavar{b}\ \isactrlbold B}%
}%
\SNIP{Hybrids-Paper-Statements:thm:gma-closed-El-0}{%
\isakeywordONE{thm}\isamarkupfalse%
\ gma{\isacharunderscore}{\kern0pt}closed{\isacharunderscore}{\kern0pt}El%
\isanewline%
}%
\SNIP{Hybrids-Paper-Statements:thm:gma-closed-El-1}{%
\isa{\isaconst{gml{\isacharunderscore}{\kern0pt}der}\ {\isacharparenleft}{\kern0pt}\isaconst{JEl}\ {\isacharbrackleft}{\kern0pt}{\isacharbrackright}{\kern0pt}\ \isavar{c}\ \isavar{A}{\isacharparenright}{\kern0pt}\ {\isasymLongrightarrow}\ {\isasymemptyset}\ {\isasymturnstile}\ \isaconst{gmk{\isacharunderscore}{\kern0pt}per}\ {\isacharparenleft}{\kern0pt}\isaconst{gms{\isacharunderscore}{\kern0pt}erT}\ \isavar{A}{\isacharparenright}{\kern0pt}\ \isaconst{gmsV}\ {\isacharbrackleft}{\kern0pt}{\isacharbrackright}{\kern0pt}\ {\isacharparenleft}{\kern0pt}\isaconst{rga{\isachardot}{\kern0pt}gmkC}\ {\isacharparenleft}{\kern0pt}\isaconst{gms{\isacharunderscore}{\kern0pt}erO}\ \isavar{c}{\isacharparenright}{\kern0pt}\ {\isacharbrackleft}{\kern0pt}{\isacharbrackright}{\kern0pt}{\isacharparenright}{\kern0pt}\ {\isacharparenleft}{\kern0pt}\isaconst{rga{\isachardot}{\kern0pt}gmkC}\ {\isacharparenleft}{\kern0pt}\isaconst{gms{\isacharunderscore}{\kern0pt}erO}\ \isavar{c}{\isacharparenright}{\kern0pt}\ {\isacharbrackleft}{\kern0pt}{\isacharbrackright}{\kern0pt}{\isacharparenright}{\kern0pt}}%
}%
\SNIP{Hybrids-Paper-Statements:thm:gma-closed-ElEq-0}{%
\isakeywordONE{thm}\isamarkupfalse%
\ gma{\isacharunderscore}{\kern0pt}closed{\isacharunderscore}{\kern0pt}ElEq%
\isanewline%
}%
\SNIP{Hybrids-Paper-Statements:thm:gma-closed-ElEq-1}{%
\isa{\isaconst{gml{\isacharunderscore}{\kern0pt}der}\ {\isacharparenleft}{\kern0pt}\isaconst{JElEq}\ {\isacharbrackleft}{\kern0pt}{\isacharbrackright}{\kern0pt}\ \isavar{a}\ \isavar{b}\ \isavar{A}{\isacharparenright}{\kern0pt}\ {\isasymLongrightarrow}\ {\isasymemptyset}\ {\isasymturnstile}\ \isaconst{gmk{\isacharunderscore}{\kern0pt}per}\ {\isacharparenleft}{\kern0pt}\isaconst{gms{\isacharunderscore}{\kern0pt}erT}\ \isavar{A}{\isacharparenright}{\kern0pt}\ \isaconst{gmsV}\ {\isacharbrackleft}{\kern0pt}{\isacharbrackright}{\kern0pt}\ {\isacharparenleft}{\kern0pt}\isaconst{rga{\isachardot}{\kern0pt}gmkC}\ {\isacharparenleft}{\kern0pt}\isaconst{gms{\isacharunderscore}{\kern0pt}erO}\ \isavar{a}{\isacharparenright}{\kern0pt}\ {\isacharbrackleft}{\kern0pt}{\isacharbrackright}{\kern0pt}{\isacharparenright}{\kern0pt}\ {\isacharparenleft}{\kern0pt}\isaconst{rga{\isachardot}{\kern0pt}gmkC}\ {\isacharparenleft}{\kern0pt}\isaconst{gms{\isacharunderscore}{\kern0pt}erO}\ \isavar{b}{\isacharparenright}{\kern0pt}\ {\isacharbrackleft}{\kern0pt}{\isacharbrackright}{\kern0pt}{\isacharparenright}{\kern0pt}}%
}%
\SNIP{Hybrids-Paper-Statements:thm:gma-cmVal-B-0}{%
\isakeywordONE{thm}\isamarkupfalse%
\ gma{\isacharunderscore}{\kern0pt}cmVal{\isacharunderscore}{\kern0pt}B%
\isanewline%
}%
\SNIP{Hybrids-Paper-Statements:thm:gma-cmVal-B-1}{%
\isa{{\isasymlbrakk}\isavar{{\isasymGamma}}\ {\isasymturnstile}\ \isavar{c}\ \isactrlbold N{\isacharsemicolon}{\kern0pt}\ \isavar{{\isasymGamma}}\ {\isasymturnstile}\ \isavar{n}\ \isactrlbold N{\isasymrbrakk}\ {\isasymLongrightarrow}\ \isavar{{\isasymGamma}}\ {\isasymturnstile}\ \isaconst{rga{\isachardot}{\kern0pt}cmVal}\ \isavar{c}\ \isavar{n}\ \isactrlbold B}%
}%
\SNIP{Hybrids-Paper-Statements:thm:gma-exqTI-0}{%
\isakeywordONE{thm}\isamarkupfalse%
\ gma{\isacharunderscore}{\kern0pt}exqTI%
\isanewline%
}%
\SNIP{Hybrids-Paper-Statements:thm:gma-exqTI-1}{%
\isa{\isactrlbold v\isactrlsub {\isadigit{0}}\ \isactrlbold N\ {\isasymtriangleright}\ {\isasymupharpoonleft}\isavar{{\isasymGamma}}\ {\isasymturnstile}\ \isavar{b}\ \isactrlbold B\ {\isasymLongrightarrow}\ \isavar{{\isasymGamma}}\ {\isasymturnstile}\ \isaconst{exq}\ \isavar{b}\ \isactrlbold B}%
}%
\SNIP{Hybrids-Paper-Statements:thm:gma-impTI-0}{%
\isakeywordONE{thm}\isamarkupfalse%
\ gma{\isacharunderscore}{\kern0pt}impTI%
\isanewline%
}%
\SNIP{Hybrids-Paper-Statements:thm:gma-impTI-1}{%
\isa{{\isasymlbrakk}\isavar{{\isasymGamma}}\ {\isasymturnstile}\ \isavar{a}\ \isactrlbold B{\isacharsemicolon}{\kern0pt}\ \isavar{{\isasymGamma}}\ {\isasymturnstile}\ \isavar{b}\ \isactrlbold B{\isasymrbrakk}\ {\isasymLongrightarrow}\ \isavar{{\isasymGamma}}\ {\isasymturnstile}\ \isavar{a}\ \isactrlbold {\isasymlongrightarrow}\ \isavar{b}\ \isactrlbold B}%
}%
\SNIP{Hybrids-Paper-Statements:thm:gma-soundT-top-0}{%
\isakeywordONE{thm}\isamarkupfalse%
\ gma{\isacharunderscore}{\kern0pt}soundT{\isacharunderscore}{\kern0pt}top%
\isanewline%
}%
\SNIP{Hybrids-Paper-Statements:thm:gma-soundT-top-1}{%
\isa{{\isasymlbrakk}\isaconst{gml{\isacharunderscore}{\kern0pt}der}\ \isavar{J}{\isacharsemicolon}{\kern0pt}\ \isaconst{gms{\isacharunderscore}{\kern0pt}gml{\isacharunderscore}{\kern0pt}vctx}\ {\isacharparenleft}{\kern0pt}\isaconst{gms{\isacharunderscore}{\kern0pt}gml{\isacharunderscore}{\kern0pt}ctx}\ \isavar{J}{\isacharparenright}{\kern0pt}{\isasymrbrakk}\ {\isasymLongrightarrow}\ \isaconst{gmkA{\isachardot}{\kern0pt}gmk{\isacharunderscore}{\kern0pt}holds}\ \isavar{J}}%
}%
\SNIP{Hybrids-Paper-Statements:thm:gma-total-fun-0}{%
\isakeywordONE{thm}\isamarkupfalse%
\ gma{\isacharunderscore}{\kern0pt}total{\isacharunderscore}{\kern0pt}fun%
\isanewline%
}%
\SNIP{Hybrids-Paper-Statements:thm:gma-total-fun-1}{%
\isa{\isaconst{gml{\isacharunderscore}{\kern0pt}der}\ {\isacharparenleft}{\kern0pt}\isaconst{JEl}\ {\isacharbrackleft}{\kern0pt}{\isacharbrackright}{\kern0pt}\ \isavar{f}\ \isaconst{gpg{\isacharunderscore}{\kern0pt}ctl{\isacharunderscore}{\kern0pt}PiNN}{\isacharparenright}{\kern0pt}\ {\isasymLongrightarrow}\ {\isasymemptyset}\ {\isasymturnstile}\ \isaconst{rga{\isachardot}{\kern0pt}dper}\ \isaconst{DN}\ {\isacharparenleft}{\kern0pt}\isaconst{rga{\isachardot}{\kern0pt}cmApp}\ {\isacharparenleft}{\kern0pt}\isaconst{rga{\isachardot}{\kern0pt}gmkC}\ {\isacharparenleft}{\kern0pt}\isaconst{gms{\isacharunderscore}{\kern0pt}erO}\ \isavar{f}{\isacharparenright}{\kern0pt}\ {\isacharbrackleft}{\kern0pt}{\isacharbrackright}{\kern0pt}{\isacharparenright}{\kern0pt}\ {\isacharparenleft}{\kern0pt}\isaconst{rga{\isachardot}{\kern0pt}cmNum}\ {\isacharparenleft}{\kern0pt}\isactrlbold n\isavar{m}{\isacharparenright}{\kern0pt}{\isacharparenright}{\kern0pt}{\isacharparenright}{\kern0pt}\ {\isacharparenleft}{\kern0pt}\isaconst{rga{\isachardot}{\kern0pt}cmApp}\ {\isacharparenleft}{\kern0pt}\isaconst{rga{\isachardot}{\kern0pt}gmkC}\ {\isacharparenleft}{\kern0pt}\isaconst{gms{\isacharunderscore}{\kern0pt}erO}\ \isavar{f}{\isacharparenright}{\kern0pt}\ {\isacharbrackleft}{\kern0pt}{\isacharbrackright}{\kern0pt}{\isacharparenright}{\kern0pt}\ {\isacharparenleft}{\kern0pt}\isaconst{rga{\isachardot}{\kern0pt}cmNum}\ {\isacharparenleft}{\kern0pt}\isactrlbold n\isavar{m}{\isacharparenright}{\kern0pt}{\isacharparenright}{\kern0pt}{\isacharparenright}{\kern0pt}}%
}%
\SNIP{Hybrids-Paper-Statements:thm:gpg-ctl-open-read-0}{%
\isakeywordONE{thm}\isamarkupfalse%
\ gpg{\isacharunderscore}{\kern0pt}ctl{\isacharunderscore}{\kern0pt}open{\isacharunderscore}{\kern0pt}read%
\isanewline%
}%
\SNIP{Hybrids-Paper-Statements:thm:gpg-ctl-open-read-1}{%
\isa{{\isasymemptyset}\ {\isasymturnstile}\ \isaconst{gmk{\isacharunderscore}{\kern0pt}per}\ \isaconst{gmsNat}\ {\isacharparenleft}{\kern0pt}\isaconst{gms{\isacharunderscore}{\kern0pt}upS}\ \isaconst{gmsV}{\isacharparenright}{\kern0pt}\ {\isacharbrackleft}{\kern0pt}\isaconst{rga{\isachardot}{\kern0pt}gmkC}\ {\isacharparenleft}{\kern0pt}\isaconst{gms{\isacharunderscore}{\kern0pt}erO}\ \isaconst{gma{\isacharunderscore}{\kern0pt}ex{\isacharunderscore}{\kern0pt}A{\isadigit{0}}}{\isacharparenright}{\kern0pt}\ {\isacharbrackleft}{\kern0pt}{\isacharbrackright}{\kern0pt}{\isacharbrackright}{\kern0pt}\ {\isacharparenleft}{\kern0pt}\isaconst{rga{\isachardot}{\kern0pt}gmkC}\ {\isacharparenleft}{\kern0pt}\isaconst{gms{\isacharunderscore}{\kern0pt}subO}\ {\isacharparenleft}{\kern0pt}\isaconst{gms{\isacharunderscore}{\kern0pt}upS}\ \isaconst{gmsV}{\isacharparenright}{\kern0pt}\ {\isacharparenleft}{\kern0pt}\isaconst{gms{\isacharunderscore}{\kern0pt}erO}\ {\isacharparenleft}{\kern0pt}\isaconst{gmlApp}\ {\isacharparenleft}{\kern0pt}\isaconst{gmlV}\ {\isadigit{0}}{\isacharparenright}{\kern0pt}\ \isaconst{gpg{\isacharunderscore}{\kern0pt}ctl{\isacharunderscore}{\kern0pt}idf}{\isacharparenright}{\kern0pt}{\isacharparenright}{\kern0pt}{\isacharparenright}{\kern0pt}\ {\isacharbrackleft}{\kern0pt}\isaconst{rga{\isachardot}{\kern0pt}gmkC}\ {\isacharparenleft}{\kern0pt}\isaconst{gms{\isacharunderscore}{\kern0pt}erO}\ \isaconst{gma{\isacharunderscore}{\kern0pt}ex{\isacharunderscore}{\kern0pt}A{\isadigit{0}}}{\isacharparenright}{\kern0pt}\ {\isacharbrackleft}{\kern0pt}{\isacharbrackright}{\kern0pt}{\isacharbrackright}{\kern0pt}{\isacharparenright}{\kern0pt}\ {\isacharparenleft}{\kern0pt}\isaconst{rga{\isachardot}{\kern0pt}gmkC}\ {\isacharparenleft}{\kern0pt}\isaconst{gms{\isacharunderscore}{\kern0pt}subO}\ {\isacharparenleft}{\kern0pt}\isaconst{gms{\isacharunderscore}{\kern0pt}upS}\ \isaconst{gmsV}{\isacharparenright}{\kern0pt}\ {\isacharparenleft}{\kern0pt}\isaconst{gms{\isacharunderscore}{\kern0pt}erO}\ {\isacharparenleft}{\kern0pt}\isaconst{gmlApp}\ {\isacharparenleft}{\kern0pt}\isaconst{gmlV}\ {\isadigit{0}}{\isacharparenright}{\kern0pt}\ \isaconst{gpg{\isacharunderscore}{\kern0pt}ctl{\isacharunderscore}{\kern0pt}idf}{\isacharparenright}{\kern0pt}{\isacharparenright}{\kern0pt}{\isacharparenright}{\kern0pt}\ {\isacharbrackleft}{\kern0pt}\isaconst{rga{\isachardot}{\kern0pt}gmkC}\ {\isacharparenleft}{\kern0pt}\isaconst{gms{\isacharunderscore}{\kern0pt}erO}\ \isaconst{gma{\isacharunderscore}{\kern0pt}ex{\isacharunderscore}{\kern0pt}A{\isadigit{0}}}{\isacharparenright}{\kern0pt}\ {\isacharbrackleft}{\kern0pt}{\isacharbrackright}{\kern0pt}{\isacharbrackright}{\kern0pt}{\isacharparenright}{\kern0pt}}%
}%
\SNIP{Hybrids-Paper-Statements:thm:rim-host-ati-0}{%
\isakeywordONE{thm}\isamarkupfalse%
\ rim{\isacharunderscore}{\kern0pt}host{\isacharunderscore}{\kern0pt}ati%
\isanewline%
}%
\SNIP{Hybrids-Paper-Statements:thm:rim-host-ati-1}{%
\isa{\isaconst{rim{\isacharunderscore}{\kern0pt}host}\ \isaconst{wft}\ \isaconst{hstep}\ {\isacharparenleft}{\kern0pt}{\isasymturnstile}{\isacharparenright}{\kern0pt}\ {\isacharparenleft}{\kern0pt}{\isasymlambda}{\isacharunderscore}{\kern0pt}{\isachardot}{\kern0pt}\ \isaconst{True}{\isacharparenright}{\kern0pt}\ \isaconst{rim{\isacharunderscore}{\kern0pt}impR}}%
}%
\SNIP{Hybrids-Paper-Statements:thm:rim-host-top-ati-0}{%
\isakeywordONE{thm}\isamarkupfalse%
\ rim{\isacharunderscore}{\kern0pt}host{\isacharunderscore}{\kern0pt}top{\isacharunderscore}{\kern0pt}ati%
\isanewline%
}%
\SNIP{Hybrids-Paper-Statements:thm:rim-host-top-ati-1}{%
\isa{\isaconst{rim{\isacharunderscore}{\kern0pt}host{\isacharunderscore}{\kern0pt}top}\ \isaconst{wft}\ \isaconst{hstep}\ {\isacharparenleft}{\kern0pt}{\isasymturnstile}{\isacharparenright}{\kern0pt}\ \isaconst{rim{\isacharunderscore}{\kern0pt}impR}}%
}%
\SNIP{Hybrids-Paper-Statements:context:gma-omhost+2-0}{%
\isakeywordONE{context}\isamarkupfalse%
\ gma{\isacharunderscore}{\kern0pt}omhost%
}%
\SNIP{Hybrids-Paper-Statements:thm:gma-bot-0}{%
\isakeywordONE{thm}\isamarkupfalse%
\ gma{\isacharunderscore}{\kern0pt}bot%
\isanewline%
}%
\SNIP{Hybrids-Paper-Statements:thm:gma-bot-1}{%
\isa{{\isasymemptyset}\ {\isasymturnstile}\ \isactrlbold S\ \isactrlbold {\isadigit{0}}\ \isactrlbold {\isacharequal}{\kern0pt}\ \isactrlbold {\isadigit{0}}\ {\isasymLongrightarrow}\ \isaconst{False}}%
}%
\SNIP{Hybrids-Paper-Statements:thm:gma-codeval-N-eq-0}{%
\isakeywordONE{thm}\isamarkupfalse%
\ gma{\isacharunderscore}{\kern0pt}codeval{\isacharunderscore}{\kern0pt}N{\isacharunderscore}{\kern0pt}eq%
\isanewline%
}%
\SNIP{Hybrids-Paper-Statements:thm:gma-codeval-N-eq-1}{%
\isa{\isaconst{gml{\isacharunderscore}{\kern0pt}der}\ {\isacharparenleft}{\kern0pt}\isaconst{JElEq}\ {\isacharbrackleft}{\kern0pt}{\isacharbrackright}{\kern0pt}\ \isavar{a}\ \isavar{b}\ \isaconst{gmlNat}{\isacharparenright}{\kern0pt}\ {\isasymLongrightarrow}\ {\isasymexists}\isabound{n}{\isachardot}{\kern0pt}\ {\isasymemptyset}\ {\isasymturnstile}\ \isaconst{rga{\isachardot}{\kern0pt}cmVal}\ {\isacharparenleft}{\kern0pt}\isaconst{rga{\isachardot}{\kern0pt}gmkC}\ {\isacharparenleft}{\kern0pt}\isaconst{gms{\isacharunderscore}{\kern0pt}erO}\ \isavar{a}{\isacharparenright}{\kern0pt}\ {\isacharbrackleft}{\kern0pt}{\isacharbrackright}{\kern0pt}{\isacharparenright}{\kern0pt}\ {\isacharparenleft}{\kern0pt}\isactrlbold n\isabound{n}{\isacharparenright}{\kern0pt}\ {\isasymand}\ {\isasymemptyset}\ {\isasymturnstile}\ \isaconst{rga{\isachardot}{\kern0pt}cmVal}\ {\isacharparenleft}{\kern0pt}\isaconst{rga{\isachardot}{\kern0pt}gmkC}\ {\isacharparenleft}{\kern0pt}\isaconst{gms{\isacharunderscore}{\kern0pt}erO}\ \isavar{b}{\isacharparenright}{\kern0pt}\ {\isacharbrackleft}{\kern0pt}{\isacharbrackright}{\kern0pt}{\isacharparenright}{\kern0pt}\ {\isacharparenleft}{\kern0pt}\isactrlbold n\isabound{n}{\isacharparenright}{\kern0pt}}%
}%
\SNIP{Hybrids-Paper-Statements:thm:gma-dperN-val-0}{%
\isakeywordONE{thm}\isamarkupfalse%
\ gma{\isacharunderscore}{\kern0pt}dperN{\isacharunderscore}{\kern0pt}val%
\isanewline%
}%
\SNIP{Hybrids-Paper-Statements:thm:gma-dperN-val-1}{%
\isa{{\isasymlbrakk}\isaconst{prf{\isacharunderscore}{\kern0pt}derives{\isachardot}{\kern0pt}entails}\ \isaconst{rga{\isachardot}{\kern0pt}derives}\ {\isasymemptyset}\ {\isacharparenleft}{\kern0pt}\isavar{c}\ \isactrlbold N{\isacharparenright}{\kern0pt}{\isacharsemicolon}{\kern0pt}\ \isaconst{prf{\isacharunderscore}{\kern0pt}derives{\isachardot}{\kern0pt}entails}\ \isaconst{rga{\isachardot}{\kern0pt}derives}\ {\isasymemptyset}\ {\isacharparenleft}{\kern0pt}\isavar{d}\ \isactrlbold N{\isacharparenright}{\kern0pt}{\isacharsemicolon}{\kern0pt}\ {\isasymemptyset}\ {\isasymturnstile}\ \isaconst{rga{\isachardot}{\kern0pt}dper}\ \isaconst{DN}\ \isavar{c}\ \isavar{d}{\isasymrbrakk}\ {\isasymLongrightarrow}\ {\isasymexists}\isabound{n}{\isachardot}{\kern0pt}\ {\isasymemptyset}\ {\isasymturnstile}\ \isaconst{rga{\isachardot}{\kern0pt}cmVal}\ \isavar{c}\ {\isacharparenleft}{\kern0pt}\isactrlbold n\isabound{n}{\isacharparenright}{\kern0pt}\ {\isasymand}\ {\isasymemptyset}\ {\isasymturnstile}\ \isaconst{rga{\isachardot}{\kern0pt}cmVal}\ \isavar{d}\ {\isacharparenleft}{\kern0pt}\isactrlbold n\isabound{n}{\isacharparenright}{\kern0pt}}%
}%
\SNIP{Hybrids-Paper-Statements:thm:gma-om-num-0}{%
\isakeywordONE{thm}\isamarkupfalse%
\ gma{\isacharunderscore}{\kern0pt}om{\isacharunderscore}{\kern0pt}num%
\isanewline%
}%
\SNIP{Hybrids-Paper-Statements:thm:gma-om-num-1}{%
\isa{{\isasymemptyset}\ {\isasymturnstile}\ \isactrlbold n\isavar{a}\ \isactrlbold {\isacharequal}{\kern0pt}\ \isactrlbold n\isavar{b}\ {\isasymLongrightarrow}\ \isavar{a}\ {\isacharequal}{\kern0pt}\ \isavar{b}}%
}%
\SNIP{Hybrids-Paper-Statements:thm:gpg-ctl-T-wrong-0}{%
\isakeywordONE{thm}\isamarkupfalse%
\ gpg{\isacharunderscore}{\kern0pt}ctl{\isacharunderscore}{\kern0pt}T{\isacharunderscore}{\kern0pt}wrong%
\isanewline%
}%
\SNIP{Hybrids-Paper-Statements:thm:gpg-ctl-T-wrong-1}{%
\isa{{\isasymnot}\ \isaconst{gml{\isacharunderscore}{\kern0pt}der}\ {\isacharparenleft}{\kern0pt}\isaconst{JElEq}\ {\isacharbrackleft}{\kern0pt}{\isacharbrackright}{\kern0pt}\ \isaconst{gpg{\isacharunderscore}{\kern0pt}ctl{\isacharunderscore}{\kern0pt}T}\ {\isacharparenleft}{\kern0pt}\isaconst{gmlSuc}\ \isaconst{gmlZero}{\isacharparenright}{\kern0pt}\ \isaconst{gmlNat}{\isacharparenright}{\kern0pt}}%
}%
\SNIP{Hybrids-Paper-Statements:context:gcalc-strip-0}{%
\isakeywordONE{context}\isamarkupfalse%
\ gcalc{\isacharunderscore}{\kern0pt}strip%
}%
\SNIP{Hybrids-Paper-Statements:thm:gmk-C-N-0}{%
\isakeywordONE{thm}\isamarkupfalse%
\ gmk{\isacharunderscore}{\kern0pt}C{\isacharunderscore}{\kern0pt}N%
\isanewline%
}%
\SNIP{Hybrids-Paper-Statements:thm:gmk-C-N-1}{%
\isa{\isaconst{gmk{\isacharunderscore}{\kern0pt}envN}\ \isavar{{\isasymGamma}}\ \isavar{{\isasymrho}}\ {\isasymLongrightarrow}\ \isavar{{\isasymGamma}}\ {\isasymturnstile}\ \isaconst{rga{\isachardot}{\kern0pt}gmkC}\ \isavar{t}\ \isavar{{\isasymrho}}\ \isactrlbold N}%
}%
\SNIP{Hybrids-Paper-Statements:thm:gmk-N-app-0}{%
\isakeywordONE{thm}\isamarkupfalse%
\ gmk{\isacharunderscore}{\kern0pt}N{\isacharunderscore}{\kern0pt}app%
\isanewline%
}%
\SNIP{Hybrids-Paper-Statements:thm:gmk-N-app-1}{%
\isa{{\isasymlbrakk}\isavar{{\isasymGamma}}\ {\isasymturnstile}\ \isavar{a}\ \isactrlbold N{\isacharsemicolon}{\kern0pt}\ \isavar{{\isasymGamma}}\ {\isasymturnstile}\ \isavar{b}\ \isactrlbold N{\isasymrbrakk}\ {\isasymLongrightarrow}\ \isavar{{\isasymGamma}}\ {\isasymturnstile}\ \isaconst{rga{\isachardot}{\kern0pt}cmApp}\ \isavar{a}\ \isavar{b}\ \isactrlbold N}%
}%
\SNIP{Hybrids-Paper-Statements:thm:gmk-andTI-0}{%
\isakeywordONE{thm}\isamarkupfalse%
\ gmk{\isacharunderscore}{\kern0pt}andTI%
\isanewline%
}%
\SNIP{Hybrids-Paper-Statements:thm:gmk-andTI-1}{%
\isa{{\isasymlbrakk}\isavar{{\isasymGamma}}\ {\isasymturnstile}\ \isavar{a}\ \isactrlbold B{\isacharsemicolon}{\kern0pt}\ \isavar{{\isasymGamma}}\ {\isasymturnstile}\ \isavar{b}\ \isactrlbold B{\isasymrbrakk}\ {\isasymLongrightarrow}\ \isavar{{\isasymGamma}}\ {\isasymturnstile}\ \isavar{a}\ \isactrlbold {\isasymand}\ \isavar{b}\ \isactrlbold B}%
}%
\SNIP{Hybrids-Paper-Statements:thm:gmk-cmVal-exq-0}{%
\isakeywordONE{thm}\isamarkupfalse%
\ gmk{\isacharunderscore}{\kern0pt}cmVal{\isacharunderscore}{\kern0pt}exq%
\isanewline%
}%
\SNIP{Hybrids-Paper-Statements:thm:gmk-cmVal-exq-1}{%
\isa{\isaconst{rga{\isachardot}{\kern0pt}cmVal}\ \isavar{c}\ \isavar{n}\ {\isacharequal}{\kern0pt}\ \isaconst{exq}\ {\isacharparenleft}{\kern0pt}\isaconst{gmk{\isacharunderscore}{\kern0pt}run}\ {\isacharparenleft}{\kern0pt}{\isasymupharpoonleft}\isavar{c}{\isacharparenright}{\kern0pt}\ \isactrlbold v\isactrlsub {\isadigit{0}}\ \isactrlbold {\isacharequal}{\kern0pt}\ \isaconst{gmk{\isacharunderscore}{\kern0pt}vst}\ {\isacharparenleft}{\kern0pt}{\isasymupharpoonleft}\isavar{n}{\isacharparenright}{\kern0pt}{\isacharparenright}{\kern0pt}}%
}%
\SNIP{Hybrids-Paper-Statements:thm:gmk-exqI-0}{%
\isakeywordONE{thm}\isamarkupfalse%
\ gmk{\isacharunderscore}{\kern0pt}exqI%
\isanewline%
}%
\SNIP{Hybrids-Paper-Statements:thm:gmk-exqI-1}{%
\isa{{\isasymlbrakk}\isavar{{\isasymGamma}}\ {\isasymturnstile}\ \isaconst{bsub}\ \isavar{a}\ \isavar{D}{\isacharsemicolon}{\kern0pt}\ \isavar{{\isasymGamma}}\ {\isasymturnstile}\ \isavar{a}\ \isactrlbold N{\isasymrbrakk}\ {\isasymLongrightarrow}\ \isavar{{\isasymGamma}}\ {\isasymturnstile}\ \isaconst{exq}\ \isavar{D}}%
}%
\SNIP{Hybrids-Paper-Statements:thm:gmk-host-pos-0}{%
\isakeywordONE{thm}\isamarkupfalse%
\ gmk{\isacharunderscore}{\kern0pt}host{\isacharunderscore}{\kern0pt}pos%
\isanewline%
}%
\SNIP{Hybrids-Paper-Statements:thm:gmk-host-pos-1}{%
\isa{\isaconst{gmk{\isacharunderscore}{\kern0pt}host}\ {\isacharparenleft}{\kern0pt}{\isasymturnstile}{\isacharparenright}{\kern0pt}\ \isaconst{gmk{\isacharunderscore}{\kern0pt}pos}}%
}%
\SNIP{Hybrids-Paper-Statements:thm:gmk-matN-B-0}{%
\isakeywordONE{thm}\isamarkupfalse%
\ gmk{\isacharunderscore}{\kern0pt}matN{\isacharunderscore}{\kern0pt}B%
\isanewline%
}%
\SNIP{Hybrids-Paper-Statements:thm:gmk-matN-B-1}{%
\isa{{\isasymlbrakk}\isavar{{\isasymGamma}}\ {\isasymturnstile}\ \isavar{x}\ \isactrlbold N{\isacharsemicolon}{\kern0pt}\ \isavar{{\isasymGamma}}\ {\isasymturnstile}\ \isavar{x{\isacharprime}{\kern0pt}}\ \isactrlbold N{\isacharsemicolon}{\kern0pt}\ \isavar{{\isasymGamma}}\ {\isasymturnstile}\ \isavar{n}\ \isactrlbold N{\isacharsemicolon}{\kern0pt}\ \isavar{{\isasymGamma}}\ {\isasymturnstile}\ \isavar{kk}\ \isactrlbold N{\isasymrbrakk}\ {\isasymLongrightarrow}\ \isavar{{\isasymGamma}}\ {\isasymturnstile}\ \isaconst{gmk{\isacharunderscore}{\kern0pt}matN}\ \isavar{x}\ \isavar{x{\isacharprime}{\kern0pt}}\ \isavar{n}\ \isavar{kk}\ \isactrlbold B}%
}%
\SNIP{Hybrids-Paper-Statements:thm:gmk-mat-B-0}{%
\isakeywordONE{thm}\isamarkupfalse%
\ gmk{\isacharunderscore}{\kern0pt}mat{\isacharunderscore}{\kern0pt}B%
\isanewline%
}%
\SNIP{Hybrids-Paper-Statements:thm:gmk-mat-B-1}{%
\isa{{\isasymlbrakk}\isaconst{gmk{\isacharunderscore}{\kern0pt}pos}\ \isavar{X}{\isacharsemicolon}{\kern0pt}\ \isaconst{gmk{\isacharunderscore}{\kern0pt}envN}\ \isavar{{\isasymGamma}}\ \isavar{{\isasymrho}}{\isacharsemicolon}{\kern0pt}\ \isavar{{\isasymGamma}}\ {\isasymturnstile}\ \isavar{x}\ \isactrlbold N{\isacharsemicolon}{\kern0pt}\ \isavar{{\isasymGamma}}\ {\isasymturnstile}\ \isavar{x{\isacharprime}{\kern0pt}}\ \isactrlbold N{\isacharsemicolon}{\kern0pt}\ \isavar{{\isasymGamma}}\ {\isasymturnstile}\ \isavar{w}\ \isactrlbold N{\isasymrbrakk}\ {\isasymLongrightarrow}\ \isavar{{\isasymGamma}}\ {\isasymturnstile}\ \isaconst{gmk{\isacharunderscore}{\kern0pt}mat}\ \isavar{X}\ \isavar{{\isasymtau}}\ \isavar{{\isasymrho}}\ \isavar{x}\ \isavar{x{\isacharprime}{\kern0pt}}\ \isavar{w}\ \isactrlbold B}%
}%
\SNIP{Hybrids-Paper-Statements:thm:gmk-run-N-0}{%
\isakeywordONE{thm}\isamarkupfalse%
\ gmk{\isacharunderscore}{\kern0pt}run{\isacharunderscore}{\kern0pt}N%
\isanewline%
}%
\SNIP{Hybrids-Paper-Statements:thm:gmk-run-N-1}{%
\isa{{\isasymlbrakk}\isavar{{\isasymGamma}}\ {\isasymturnstile}\ \isavar{c}\ \isactrlbold N{\isacharsemicolon}{\kern0pt}\ \isavar{{\isasymGamma}}\ {\isasymturnstile}\ \isavar{k}\ \isactrlbold N{\isasymrbrakk}\ {\isasymLongrightarrow}\ \isavar{{\isasymGamma}}\ {\isasymturnstile}\ \isaconst{gmk{\isacharunderscore}{\kern0pt}run}\ \isavar{c}\ \isavar{k}\ \isactrlbold N}%
}%
\SNIP{Hybrids-Paper-Statements:thm:gmk-vst-N-0}{%
\isakeywordONE{thm}\isamarkupfalse%
\ gmk{\isacharunderscore}{\kern0pt}vst{\isacharunderscore}{\kern0pt}N%
\isanewline%
}%
\SNIP{Hybrids-Paper-Statements:thm:gmk-vst-N-1}{%
\isa{\isavar{{\isasymGamma}}\ {\isasymturnstile}\ \isavar{n}\ \isactrlbold N\ {\isasymLongrightarrow}\ \isavar{{\isasymGamma}}\ {\isasymturnstile}\ \isaconst{gmk{\isacharunderscore}{\kern0pt}vst}\ \isavar{n}\ \isactrlbold N}%
}%
\SNIP{Hybrids-Paper-Statements:thm:rim-hyp-per-0}{%
\isakeywordONE{thm}\isamarkupfalse%
\ rim{\isacharunderscore}{\kern0pt}hyp{\isacharunderscore}{\kern0pt}per%
\isanewline%
}%
\SNIP{Hybrids-Paper-Statements:thm:rim-hyp-per-1}{%
\isa{{\isasymlbrakk}\isavar{{\isasymGamma}}\ {\isasymturnstile}\ \isaconst{rim{\isacharunderscore}{\kern0pt}hyp}\ \isavar{imp}\ \isavar{X}\ \isavar{{\isasymtau}}\ \isavar{{\isasymrho}}\ \isavar{x}\ \isavar{x{\isacharprime}{\kern0pt}}\ \isavar{w}{\isacharsemicolon}{\kern0pt}\ \isaconst{gmk{\isacharunderscore}{\kern0pt}envN}\ \isavar{{\isasymGamma}}\ \isavar{{\isasymrho}}{\isacharsemicolon}{\kern0pt}\ \isavar{{\isasymGamma}}\ {\isasymturnstile}\ \isavar{x}\ \isactrlbold N{\isacharsemicolon}{\kern0pt}\ \isavar{{\isasymGamma}}\ {\isasymturnstile}\ \isavar{x{\isacharprime}{\kern0pt}}\ \isactrlbold N{\isacharsemicolon}{\kern0pt}\ \isavar{{\isasymGamma}}\ {\isasymturnstile}\ \isavar{w}\ \isactrlbold N{\isasymrbrakk}\ {\isasymLongrightarrow}\ \isavar{{\isasymGamma}}\ {\isasymturnstile}\ \isaconst{rim{\isacharunderscore}{\kern0pt}per}\ \isavar{imp}\ \isavar{X}\ \isavar{{\isasymtau}}\ \isavar{{\isasymrho}}\ \isavar{x}\ \isavar{x{\isacharprime}{\kern0pt}}}%
}%
\SNIP{Hybrids-Paper-Statements:context:gmk-host+2-0}{%
\isakeywordONE{context}\isamarkupfalse%
\ gmk{\isacharunderscore}{\kern0pt}host%
}%
\SNIP{Hybrids-Paper-Statements:thm:gmk-N01-E-0}{%
\isakeywordONE{thm}\isamarkupfalse%
\ gmk{\isacharunderscore}{\kern0pt}N{\isadigit{0}}{\isadigit{1}}{\isacharunderscore}{\kern0pt}E%
\isanewline%
}%
\SNIP{Hybrids-Paper-Statements:thm:gmk-N01-E-1}{%
\isa{{\isasymlbrakk}\isavar{{\isasymTheta}}\ {\isasymturnstile}\ \isaconst{rga{\isachardot}{\kern0pt}dper}\ \isaconst{DN}\ {\isacharparenleft}{\kern0pt}\isaconst{rga{\isachardot}{\kern0pt}cmNum}\ \isactrlbold {\isadigit{0}}{\isacharparenright}{\kern0pt}\ {\isacharparenleft}{\kern0pt}\isaconst{rga{\isachardot}{\kern0pt}cmApp}\ \isaconst{rga{\isachardot}{\kern0pt}cmSuc}\ {\isacharparenleft}{\kern0pt}\isaconst{rga{\isachardot}{\kern0pt}cmNum}\ \isactrlbold {\isadigit{0}}{\isacharparenright}{\kern0pt}{\isacharparenright}{\kern0pt}{\isacharsemicolon}{\kern0pt}\ \isaconst{wft}\ \isavar{c}{\isasymrbrakk}\ {\isasymLongrightarrow}\ \isavar{{\isasymTheta}}\ {\isasymturnstile}\ \isavar{c}}%
}%
\SNIP{Hybrids-Paper-Statements:thm:gmk-N-val-0}{%
\isakeywordONE{thm}\isamarkupfalse%
\ gmk{\isacharunderscore}{\kern0pt}N{\isacharunderscore}{\kern0pt}val%
\isanewline%
}%
\SNIP{Hybrids-Paper-Statements:thm:gmk-N-val-1}{%
\isa{\isavar{{\isasymTheta}}\ {\isasymturnstile}\ \isavar{n}\ \isactrlbold N\ {\isasymLongrightarrow}\ \isavar{{\isasymTheta}}\ {\isasymturnstile}\ \isaconst{gmk{\isacharunderscore}{\kern0pt}per}\ \isaconst{gmsNat}\ \isavar{{\isasymtau}}\ \isavar{{\isasymrho}}\ {\isacharparenleft}{\kern0pt}\isaconst{rga{\isachardot}{\kern0pt}cmNum}\ \isavar{n}{\isacharparenright}{\kern0pt}\ {\isacharparenleft}{\kern0pt}\isaconst{rga{\isachardot}{\kern0pt}cmNum}\ \isavar{n}{\isacharparenright}{\kern0pt}}%
}%
\SNIP{Hybrids-Paper-Statements:thm:gmk-adm-decS-0}{%
\isakeywordONE{thm}\isamarkupfalse%
\ gmk{\isacharunderscore}{\kern0pt}adm{\isacharunderscore}{\kern0pt}decS%
\isanewline%
}%
\SNIP{Hybrids-Paper-Statements:thm:gmk-adm-decS-1}{%
\isa{{\isasymlbrakk}\isafree{adm}\ \isavar{X}{\isacharsemicolon}{\kern0pt}\ {\isasymforall}\isabound{e}{\isasymin}\isaconst{set}\ \isavar{{\isasymrho}}{\isachardot}{\kern0pt}\ \isavar{{\isasymGamma}}\ {\isasymturnstile}\ \isabound{e}\ \isactrlbold N{\isacharsemicolon}{\kern0pt}\ \isavar{{\isasymGamma}}\ {\isasymturnstile}\ \isavar{x}\ \isactrlbold N{\isacharsemicolon}{\kern0pt}\ \isavar{{\isasymGamma}}\ {\isasymturnstile}\ \isavar{x{\isacharprime}{\kern0pt}}\ \isactrlbold N{\isacharsemicolon}{\kern0pt}\ \isavar{{\isasymGamma}}\ {\isasymturnstile}\ \isavar{w}\ \isactrlbold N{\isasymrbrakk}\ {\isasymLongrightarrow}\ \isavar{{\isasymGamma}}\ {\isasymturnstile}\ \isaconst{gmk{\isacharunderscore}{\kern0pt}hyp}\ \isavar{X}\ \isavar{{\isasymtau}}\ \isavar{{\isasymrho}}\ \isavar{x}\ \isavar{x{\isacharprime}{\kern0pt}}\ \isavar{w}\ \isactrlbold B}%
}%
\SNIP{Hybrids-Paper-Statements:thm:gmk-fin0-E-0}{%
\isakeywordONE{thm}\isamarkupfalse%
\ gmk{\isacharunderscore}{\kern0pt}fin{\isadigit{0}}{\isacharunderscore}{\kern0pt}E%
\isanewline%
}%
\SNIP{Hybrids-Paper-Statements:thm:gmk-fin0-E-1}{%
\isa{{\isasymlbrakk}\isavar{{\isasymTheta}}\ {\isasymturnstile}\ \isaconst{gmk{\isacharunderscore}{\kern0pt}per}\ {\isacharparenleft}{\kern0pt}\isaconst{gmsFin}\ {\isadigit{0}}{\isacharparenright}{\kern0pt}\ \isavar{{\isasymtau}}\ \isavar{{\isasymrho}}\ \isavar{z}\ \isavar{z{\isacharprime}{\kern0pt}}{\isacharsemicolon}{\kern0pt}\ \isavar{{\isasymTheta}}\ {\isasymturnstile}\ \isavar{z}\ \isactrlbold N{\isacharsemicolon}{\kern0pt}\ \isavar{{\isasymTheta}}\ {\isasymturnstile}\ \isavar{z{\isacharprime}{\kern0pt}}\ \isactrlbold N{\isacharsemicolon}{\kern0pt}\ \isaconst{wft}\ \isavar{c}{\isasymrbrakk}\ {\isasymLongrightarrow}\ \isavar{{\isasymTheta}}\ {\isasymturnstile}\ \isavar{c}}%
}%
\SNIP{Hybrids-Paper-Statements:thm:gmk-holds-rimeq-0}{%
\isakeywordONE{thm}\isamarkupfalse%
\ gmk{\isacharunderscore}{\kern0pt}holds{\isacharunderscore}{\kern0pt}rimeq%
\isanewline%
}%
\SNIP{Hybrids-Paper-Statements:thm:gmk-holds-rimeq-1}{%
\isa{\isaconst{rim{\isacharunderscore}{\kern0pt}host{\isachardot}{\kern0pt}rim{\isacharunderscore}{\kern0pt}holds}\ {\isacharparenleft}{\kern0pt}{\isasymturnstile}{\isacharparenright}{\kern0pt}\ \isafree{adm}\ \isaconst{rim{\isacharunderscore}{\kern0pt}impR}\ {\isacharequal}{\kern0pt}\ \isaconst{gmk{\isacharunderscore}{\kern0pt}holds}}%
}%
\SNIP{Hybrids-Paper-Statements:thm:gmk-sE-D-0}{%
\isakeywordONE{thm}\isamarkupfalse%
\ gmk{\isacharunderscore}{\kern0pt}sE{\isacharunderscore}{\kern0pt}D%
\isanewline%
}%
\SNIP{Hybrids-Paper-Statements:thm:gmk-sE-D-1}{%
\isa{{\isasymlbrakk}\isaconst{gmk{\isacharunderscore}{\kern0pt}sE}\ \isavar{{\isasymDelta}}\ \isavar{a}\ \isavar{X}{\isacharsemicolon}{\kern0pt}\ \isaconst{gmk{\isacharunderscore}{\kern0pt}Rel}\ \isavar{{\isasymTheta}}\ \isavar{{\isasymDelta}}\ \isavar{{\isasymtau}}\ \isavar{{\isasymrho}}\ \isavar{{\isasymtau}{\isacharprime}{\kern0pt}}\ \isavar{{\isasymrho}{\isacharprime}{\kern0pt}}{\isasymrbrakk}\ {\isasymLongrightarrow}\ \isavar{{\isasymTheta}}\ {\isasymturnstile}\ \isaconst{gmk{\isacharunderscore}{\kern0pt}per}\ \isavar{X}\ \isavar{{\isasymtau}}\ \isavar{{\isasymrho}}\ {\isacharparenleft}{\kern0pt}\isaconst{rga{\isachardot}{\kern0pt}gmkC}\ {\isacharparenleft}{\kern0pt}\isaconst{gms{\isacharunderscore}{\kern0pt}subO}\ \isavar{{\isasymtau}}\ \isavar{a}{\isacharparenright}{\kern0pt}\ \isavar{{\isasymrho}}{\isacharparenright}{\kern0pt}\ {\isacharparenleft}{\kern0pt}\isaconst{rga{\isachardot}{\kern0pt}gmkC}\ {\isacharparenleft}{\kern0pt}\isaconst{gms{\isacharunderscore}{\kern0pt}subO}\ \isavar{{\isasymtau}{\isacharprime}{\kern0pt}}\ \isavar{a}{\isacharparenright}{\kern0pt}\ \isavar{{\isasymrho}{\isacharprime}{\kern0pt}}{\isacharparenright}{\kern0pt}}%
}%
\SNIP{Hybrids-Paper-Statements:thm:gmk-sE-T-0}{%
\isakeywordONE{thm}\isamarkupfalse%
\ gmk{\isacharunderscore}{\kern0pt}sE{\isacharunderscore}{\kern0pt}T%
\isanewline%
}%
\SNIP{Hybrids-Paper-Statements:thm:gmk-sE-T-1}{%
\isa{\isaconst{gmk{\isacharunderscore}{\kern0pt}sE}\ \isavar{{\isasymDelta}}\ \isavar{a}\ \isavar{X}\ {\isasymLongrightarrow}\ \isaconst{gmk{\isacharunderscore}{\kern0pt}sT}\ \isavar{{\isasymDelta}}\ \isavar{X}}%
}%
\SNIP{Hybrids-Paper-Statements:thm:gmk-sT-KT-0}{%
\isakeywordONE{thm}\isamarkupfalse%
\ gmk{\isacharunderscore}{\kern0pt}sT{\isacharunderscore}{\kern0pt}KT%
\isanewline%
}%
\SNIP{Hybrids-Paper-Statements:thm:gmk-sT-KT-1}{%
\isa{\isaconst{gmk{\isacharunderscore}{\kern0pt}sT}\ \isavar{{\isasymDelta}}\ \isavar{X}\ {\isasymLongrightarrow}\ \isaconst{gmk{\isacharunderscore}{\kern0pt}KT}\ \isavar{{\isasymDelta}}\ \isavar{X}}%
}%
\SNIP{Hybrids-Paper-Statements:thm:gmk-soundG-0}{%
\isakeywordONE{thm}\isamarkupfalse%
\ gmk{\isacharunderscore}{\kern0pt}soundG%
\isanewline%
}%
\SNIP{Hybrids-Paper-Statements:thm:gmk-soundG-1}{%
\isa{{\isasymlbrakk}{\isasymAnd}\isabound{A}{\isachardot}{\kern0pt}\ \isavar{jA}\ \isabound{A}\ {\isasymLongrightarrow}\ \isafree{adm}\ {\isacharparenleft}{\kern0pt}\isaconst{gms{\isacharunderscore}{\kern0pt}erT}\ \isabound{A}{\isacharparenright}{\kern0pt}{\isacharsemicolon}{\kern0pt}\ \isaconst{gml{\isacharunderscore}{\kern0pt}derGF}\ \isavar{jA}\ \isavar{n}\ \isavar{J}{\isacharsemicolon}{\kern0pt}\ \isaconst{gmk{\isacharunderscore}{\kern0pt}vctxGF}\ \isavar{jA}\ \isavar{n}\ {\isacharparenleft}{\kern0pt}\isaconst{gms{\isacharunderscore}{\kern0pt}gml{\isacharunderscore}{\kern0pt}ctx}\ \isavar{J}{\isacharparenright}{\kern0pt}{\isasymrbrakk}\ {\isasymLongrightarrow}\ \isaconst{gmk{\isacharunderscore}{\kern0pt}holds}\ \isavar{J}}%
}%
\SNIP{Hybrids-Paper-Statements:thm:rim-host-R-0}{%
\isakeywordONE{thm}\isamarkupfalse%
\ rim{\isacharunderscore}{\kern0pt}host{\isacharunderscore}{\kern0pt}R%
\isanewline%
}%
\SNIP{Hybrids-Paper-Statements:thm:rim-host-R-1}{%
\isa{\isaconst{rim{\isacharunderscore}{\kern0pt}host}\ \isaconst{wft}\ \isaconst{hstep}\ {\isacharparenleft}{\kern0pt}{\isasymturnstile}{\isacharparenright}{\kern0pt}\ \isafree{adm}\ \isaconst{rim{\isacharunderscore}{\kern0pt}impR}}%
}%
\SNIP{Hybrids-Paper-Statements:context:gmk-srcG-0}{%
\isakeywordONE{context}\isamarkupfalse%
\ gmk{\isacharunderscore}{\kern0pt}srcG%
}%
\SNIP{Hybrids-Paper-Statements:thm:gmk-srcG-iCtx-0}{%
\isakeywordONE{thm}\isamarkupfalse%
\ gmk{\isacharunderscore}{\kern0pt}srcG{\isacharunderscore}{\kern0pt}iCtx%
\isanewline%
}%
\SNIP{Hybrids-Paper-Statements:thm:gmk-srcG-iCtx-1}{%
\isa{\isaconst{gmk{\isacharunderscore}{\kern0pt}vctxGF}\ \isafree{jAdm}\ \isavar{n}\ \isavar{{\isasymGamma}}\ {\isasymLongrightarrow}\ \isaconst{gms{\isacharunderscore}{\kern0pt}iCtx}\ \isavar{{\isasymGamma}}}%
}%
\SNIP{Hybrids-Paper-Statements:thm:gmk-srcG-read-0}{%
\isakeywordONE{thm}\isamarkupfalse%
\ gmk{\isacharunderscore}{\kern0pt}srcG{\isacharunderscore}{\kern0pt}read%
\isanewline%
}%
\SNIP{Hybrids-Paper-Statements:thm:gmk-srcG-read-1}{%
\isa{{\isasymlbrakk}\isaconst{gml{\isacharunderscore}{\kern0pt}derGF}\ \isafree{jAdm}\ \isavar{n}\ \isavar{J}{\isacharsemicolon}{\kern0pt}\ \isaconst{gmk{\isacharunderscore}{\kern0pt}vctxGF}\ \isafree{jAdm}\ \isavar{n}\ {\isacharparenleft}{\kern0pt}\isaconst{gms{\isacharunderscore}{\kern0pt}gml{\isacharunderscore}{\kern0pt}ctx}\ \isavar{J}{\isacharparenright}{\kern0pt}{\isasymrbrakk}\ {\isasymLongrightarrow}\ \isaconst{gmk{\isacharunderscore}{\kern0pt}readJ}\ \isavar{J}}%
}%
\SNIP{Hybrids-Paper-Statements:thm:gmk-srcG-rulesG-0}{%
\isakeywordONE{thm}\isamarkupfalse%
\ gmk{\isacharunderscore}{\kern0pt}srcG{\isacharunderscore}{\kern0pt}rulesG%
\isanewline%
}%
\SNIP{Hybrids-Paper-Statements:thm:gmk-srcG-rulesG-1}{%
\isa{\isaconst{gml{\isacharunderscore}{\kern0pt}rulesG}\ \isafree{jAdm}\ \isaconst{gms{\isacharunderscore}{\kern0pt}iTy}\ \isaconst{gms{\isacharunderscore}{\kern0pt}iTyEq}\ \isaconst{gms{\isacharunderscore}{\kern0pt}iEl}\ \isaconst{gms{\isacharunderscore}{\kern0pt}iElEq}\ \isaconst{gms{\isacharunderscore}{\kern0pt}iMor}}%
}%
\SNIP{Hybrids-Paper-Statements:context:gml-nat+2-0}{%
\isakeywordONE{context}\isamarkupfalse%
\ gml{\isacharunderscore}{\kern0pt}nat%
}%
\SNIP{Hybrids-Paper-Statements:thm:gml-N-ind-0}{%
\isakeywordONE{thm}\isamarkupfalse%
\ gml{\isacharunderscore}{\kern0pt}N{\isacharunderscore}{\kern0pt}ind%
\isanewline%
}%
\SNIP{Hybrids-Paper-Statements:thm:gml-N-ind-1}{%
\isa{{\isasymlbrakk}\isaconst{wfcW}\ \isafree{W}\ \isavar{{\isasymDelta}}{\isacharsemicolon}{\kern0pt}\ \isafree{W}\ \isavar{P}{\isacharsemicolon}{\kern0pt}\ {\isasymAnd}\isabound{{\isasymDelta}{\isacharprime}{\kern0pt}}\ \isabound{x}{\isachardot}{\kern0pt}\ {\isasymlbrakk}\isaconst{wfcW}\ \isafree{W}\ \isabound{{\isasymDelta}{\isacharprime}{\kern0pt}}{\isacharsemicolon}{\kern0pt}\ {\isasymAnd}\isabound{{\isasymphi}}{\isachardot}{\kern0pt}\ \isavar{{\isasymDelta}}\ {\isasymturnstile}\ \isabound{{\isasymphi}}\ {\isasymLongrightarrow}\ \isabound{{\isasymDelta}{\isacharprime}{\kern0pt}}\ {\isasymturnstile}\ \isabound{{\isasymphi}}{\isacharsemicolon}{\kern0pt}\ \isabound{{\isasymDelta}{\isacharprime}{\kern0pt}}\ {\isasymturnstile}\ \isafree{sS}\ \isabound{x}{\isacharsemicolon}{\kern0pt}\ \isabound{{\isasymDelta}{\isacharprime}{\kern0pt}}\ {\isasymturnstile}\ \isafree{sMem}\ \isabound{x}\ \isaconst{gml{\isacharunderscore}{\kern0pt}N}{\isasymrbrakk}\ {\isasymLongrightarrow}\ \isabound{{\isasymDelta}{\isacharprime}{\kern0pt}}\ {\isasymturnstile}\ \isaconst{bsub}\ \isabound{x}\ \isavar{P}\ \isactrlbold B{\isacharsemicolon}{\kern0pt}\ \isavar{{\isasymDelta}}\ {\isasymturnstile}\ \isaconst{bsub}\ \isafree{sEmp}\ \isavar{P}{\isacharsemicolon}{\kern0pt}\ {\isasymAnd}\isabound{{\isasymDelta}{\isacharprime}{\kern0pt}}\ \isabound{x}{\isachardot}{\kern0pt}\ {\isasymlbrakk}\isaconst{wfcW}\ \isafree{W}\ \isabound{{\isasymDelta}{\isacharprime}{\kern0pt}}{\isacharsemicolon}{\kern0pt}\ {\isasymAnd}\isabound{{\isasymphi}}{\isachardot}{\kern0pt}\ \isavar{{\isasymDelta}}\ {\isasymturnstile}\ \isabound{{\isasymphi}}\ {\isasymLongrightarrow}\ \isabound{{\isasymDelta}{\isacharprime}{\kern0pt}}\ {\isasymturnstile}\ \isabound{{\isasymphi}}{\isacharsemicolon}{\kern0pt}\ \isabound{{\isasymDelta}{\isacharprime}{\kern0pt}}\ {\isasymturnstile}\ \isafree{sS}\ \isabound{x}{\isacharsemicolon}{\kern0pt}\ \isabound{{\isasymDelta}{\isacharprime}{\kern0pt}}\ {\isasymturnstile}\ \isafree{sMem}\ \isabound{x}\ \isaconst{gml{\isacharunderscore}{\kern0pt}N}{\isacharsemicolon}{\kern0pt}\ \isabound{{\isasymDelta}{\isacharprime}{\kern0pt}}\ {\isasymturnstile}\ \isaconst{bsub}\ \isabound{x}\ \isavar{P}{\isasymrbrakk}\ {\isasymLongrightarrow}\ \isabound{{\isasymDelta}{\isacharprime}{\kern0pt}}\ {\isasymturnstile}\ \isaconst{bsub}\ {\isacharparenleft}{\kern0pt}\isaconst{gml{\isacharunderscore}{\kern0pt}suc}\ \isabound{x}{\isacharparenright}{\kern0pt}\ \isavar{P}{\isacharsemicolon}{\kern0pt}\ \isavar{{\isasymDelta}}\ {\isasymturnstile}\ \isafree{sMem}\ \isavar{n}\ \isaconst{gml{\isacharunderscore}{\kern0pt}N}{\isasymrbrakk}\ {\isasymLongrightarrow}\ \isavar{{\isasymDelta}}\ {\isasymturnstile}\ \isaconst{bsub}\ \isavar{n}\ \isavar{P}}%
}%
\SNIP{Hybrids-Paper-Statements:thm:gml-R-ex-0}{%
\isakeywordONE{thm}\isamarkupfalse%
\ gml{\isacharunderscore}{\kern0pt}R{\isacharunderscore}{\kern0pt}ex%
\isanewline%
}%
\SNIP{Hybrids-Paper-Statements:thm:gml-R-ex-1}{%
\isa{{\isasymlbrakk}\isaconst{wfcW}\ \isafree{W}\ \isavar{{\isasymDelta}}{\isacharsemicolon}{\kern0pt}\ \isavar{{\isasymDelta}}\ {\isasymturnstile}\ \isafree{sS}\ \isavar{F}{\isacharsemicolon}{\kern0pt}\ \isavar{{\isasymDelta}}\ {\isasymturnstile}\ \isafree{sS}\ \isavar{z}{\isacharsemicolon}{\kern0pt}\ \isavar{{\isasymDelta}}\ {\isasymturnstile}\ \isafree{sS}\ \isavar{G}{\isacharsemicolon}{\kern0pt}\ \isavar{{\isasymDelta}}\ {\isasymturnstile}\ \isafree{sMem}\ \isavar{z}\ {\isacharparenleft}{\kern0pt}\isaconst{gml{\isacharunderscore}{\kern0pt}app}\ \isavar{F}\ \isafree{sEmp}{\isacharparenright}{\kern0pt}{\isacharsemicolon}{\kern0pt}\ {\isasymAnd}\isabound{{\isasymDelta}{\isacharprime}{\kern0pt}}\ \isabound{m}\ \isabound{y}{\isachardot}{\kern0pt}\ {\isasymlbrakk}\isaconst{wfcW}\ \isafree{W}\ \isabound{{\isasymDelta}{\isacharprime}{\kern0pt}}{\isacharsemicolon}{\kern0pt}\ {\isasymAnd}\isabound{{\isasymphi}}{\isachardot}{\kern0pt}\ \isavar{{\isasymDelta}}\ {\isasymturnstile}\ \isabound{{\isasymphi}}\ {\isasymLongrightarrow}\ \isabound{{\isasymDelta}{\isacharprime}{\kern0pt}}\ {\isasymturnstile}\ \isabound{{\isasymphi}}{\isacharsemicolon}{\kern0pt}\ \isabound{{\isasymDelta}{\isacharprime}{\kern0pt}}\ {\isasymturnstile}\ \isafree{sMem}\ \isabound{m}\ \isaconst{gml{\isacharunderscore}{\kern0pt}N}{\isacharsemicolon}{\kern0pt}\ \isabound{{\isasymDelta}{\isacharprime}{\kern0pt}}\ {\isasymturnstile}\ \isafree{sMem}\ \isabound{y}\ {\isacharparenleft}{\kern0pt}\isaconst{gml{\isacharunderscore}{\kern0pt}app}\ \isavar{F}\ \isabound{m}{\isacharparenright}{\kern0pt}{\isasymrbrakk}\ {\isasymLongrightarrow}\ \isabound{{\isasymDelta}{\isacharprime}{\kern0pt}}\ {\isasymturnstile}\ \isafree{sMem}\ {\isacharparenleft}{\kern0pt}\isaconst{gml{\isacharunderscore}{\kern0pt}app}\ {\isacharparenleft}{\kern0pt}\isaconst{gml{\isacharunderscore}{\kern0pt}app}\ \isavar{G}\ \isabound{m}{\isacharparenright}{\kern0pt}\ \isabound{y}{\isacharparenright}{\kern0pt}\ {\isacharparenleft}{\kern0pt}\isaconst{gml{\isacharunderscore}{\kern0pt}app}\ \isavar{F}\ {\isacharparenleft}{\kern0pt}\isaconst{gml{\isacharunderscore}{\kern0pt}suc}\ \isabound{m}{\isacharparenright}{\kern0pt}{\isacharparenright}{\kern0pt}{\isacharsemicolon}{\kern0pt}\ \isaconst{wfcW}\ \isafree{W}\ \isavar{{\isasymDelta}{\isadigit{1}}{\isachardot}{\kern0pt}{\isadigit{0}}}{\isacharsemicolon}{\kern0pt}\ {\isasymAnd}\isabound{{\isasymphi}}{\isachardot}{\kern0pt}\ \isavar{{\isasymDelta}}\ {\isasymturnstile}\ \isabound{{\isasymphi}}\ {\isasymLongrightarrow}\ \isavar{{\isasymDelta}{\isadigit{1}}{\isachardot}{\kern0pt}{\isadigit{0}}}\ {\isasymturnstile}\ \isabound{{\isasymphi}}{\isacharsemicolon}{\kern0pt}\ \isavar{{\isasymDelta}{\isadigit{1}}{\isachardot}{\kern0pt}{\isadigit{0}}}\ {\isasymturnstile}\ \isafree{sMem}\ \isavar{n}\ \isaconst{gml{\isacharunderscore}{\kern0pt}N}{\isasymrbrakk}\ {\isasymLongrightarrow}\ \isavar{{\isasymDelta}{\isadigit{1}}{\isachardot}{\kern0pt}{\isadigit{0}}}\ {\isasymturnstile}\ \isaconst{gml{\isacharunderscore}{\kern0pt}hasv}\ \isavar{F}\ {\isacharparenleft}{\kern0pt}\isaconst{gml{\isacharunderscore}{\kern0pt}R}\ \isavar{F}\ \isavar{z}\ \isavar{G}{\isacharparenright}{\kern0pt}\ \isavar{n}}%
}%
\SNIP{Hybrids-Paper-Statements:thm:gml-R-pi-0}{%
\isakeywordONE{thm}\isamarkupfalse%
\ gml{\isacharunderscore}{\kern0pt}R{\isacharunderscore}{\kern0pt}pi%
\isanewline%
}%
\SNIP{Hybrids-Paper-Statements:thm:gml-R-pi-1}{%
\isa{{\isasymlbrakk}\isaconst{wfcW}\ \isafree{W}\ \isavar{{\isasymDelta}}{\isacharsemicolon}{\kern0pt}\ \isavar{{\isasymDelta}}\ {\isasymturnstile}\ \isafree{sS}\ \isavar{F}{\isacharsemicolon}{\kern0pt}\ \isavar{{\isasymDelta}}\ {\isasymturnstile}\ \isafree{sS}\ \isavar{z}{\isacharsemicolon}{\kern0pt}\ \isavar{{\isasymDelta}}\ {\isasymturnstile}\ \isafree{sS}\ \isavar{G}{\isacharsemicolon}{\kern0pt}\ \isavar{{\isasymDelta}}\ {\isasymturnstile}\ \isafree{sMem}\ \isavar{z}\ {\isacharparenleft}{\kern0pt}\isaconst{gml{\isacharunderscore}{\kern0pt}app}\ \isavar{F}\ \isafree{sEmp}{\isacharparenright}{\kern0pt}{\isacharsemicolon}{\kern0pt}\ {\isasymAnd}\isabound{{\isasymDelta}{\isacharprime}{\kern0pt}}\ \isabound{m}\ \isabound{y}{\isachardot}{\kern0pt}\ {\isasymlbrakk}\isaconst{wfcW}\ \isafree{W}\ \isabound{{\isasymDelta}{\isacharprime}{\kern0pt}}{\isacharsemicolon}{\kern0pt}\ {\isasymAnd}\isabound{{\isasymphi}}{\isachardot}{\kern0pt}\ \isavar{{\isasymDelta}}\ {\isasymturnstile}\ \isabound{{\isasymphi}}\ {\isasymLongrightarrow}\ \isabound{{\isasymDelta}{\isacharprime}{\kern0pt}}\ {\isasymturnstile}\ \isabound{{\isasymphi}}{\isacharsemicolon}{\kern0pt}\ \isabound{{\isasymDelta}{\isacharprime}{\kern0pt}}\ {\isasymturnstile}\ \isafree{sMem}\ \isabound{m}\ \isaconst{gml{\isacharunderscore}{\kern0pt}N}{\isacharsemicolon}{\kern0pt}\ \isabound{{\isasymDelta}{\isacharprime}{\kern0pt}}\ {\isasymturnstile}\ \isafree{sMem}\ \isabound{y}\ {\isacharparenleft}{\kern0pt}\isaconst{gml{\isacharunderscore}{\kern0pt}app}\ \isavar{F}\ \isabound{m}{\isacharparenright}{\kern0pt}{\isasymrbrakk}\ {\isasymLongrightarrow}\ \isabound{{\isasymDelta}{\isacharprime}{\kern0pt}}\ {\isasymturnstile}\ \isafree{sMem}\ {\isacharparenleft}{\kern0pt}\isaconst{gml{\isacharunderscore}{\kern0pt}app}\ {\isacharparenleft}{\kern0pt}\isaconst{gml{\isacharunderscore}{\kern0pt}app}\ \isavar{G}\ \isabound{m}{\isacharparenright}{\kern0pt}\ \isabound{y}{\isacharparenright}{\kern0pt}\ {\isacharparenleft}{\kern0pt}\isaconst{gml{\isacharunderscore}{\kern0pt}app}\ \isavar{F}\ {\isacharparenleft}{\kern0pt}\isaconst{gml{\isacharunderscore}{\kern0pt}suc}\ \isabound{m}{\isacharparenright}{\kern0pt}{\isacharparenright}{\kern0pt}{\isasymrbrakk}\ {\isasymLongrightarrow}\ \isavar{{\isasymDelta}}\ {\isasymturnstile}\ \isafree{sMem}\ {\isacharparenleft}{\kern0pt}\isaconst{gml{\isacharunderscore}{\kern0pt}R}\ \isavar{F}\ \isavar{z}\ \isavar{G}{\isacharparenright}{\kern0pt}\ {\isacharparenleft}{\kern0pt}\isaconst{gml{\isacharunderscore}{\kern0pt}pi}\ \isaconst{gml{\isacharunderscore}{\kern0pt}N}\ {\isacharparenleft}{\kern0pt}\isaconst{gml{\isacharunderscore}{\kern0pt}fam}\ \isavar{F}{\isacharparenright}{\kern0pt}{\isacharparenright}{\kern0pt}}%
}%
\SNIP{Hybrids-Paper-Statements:thm:gml-R-un-0}{%
\isakeywordONE{thm}\isamarkupfalse%
\ gml{\isacharunderscore}{\kern0pt}R{\isacharunderscore}{\kern0pt}un%
\isanewline%
}%
\SNIP{Hybrids-Paper-Statements:thm:gml-R-un-1}{%
\isa{{\isasymlbrakk}\isaconst{wfcW}\ \isafree{W}\ \isavar{{\isasymDelta}}{\isacharsemicolon}{\kern0pt}\ \isavar{{\isasymDelta}}\ {\isasymturnstile}\ \isafree{sS}\ \isavar{F}{\isacharsemicolon}{\kern0pt}\ \isavar{{\isasymDelta}}\ {\isasymturnstile}\ \isafree{sS}\ \isavar{z}{\isacharsemicolon}{\kern0pt}\ \isavar{{\isasymDelta}}\ {\isasymturnstile}\ \isafree{sS}\ \isavar{G}{\isacharsemicolon}{\kern0pt}\ \isavar{{\isasymDelta}}\ {\isasymturnstile}\ \isafree{sMem}\ \isavar{z}\ {\isacharparenleft}{\kern0pt}\isaconst{gml{\isacharunderscore}{\kern0pt}app}\ \isavar{F}\ \isafree{sEmp}{\isacharparenright}{\kern0pt}{\isacharsemicolon}{\kern0pt}\ {\isasymAnd}\isabound{{\isasymDelta}{\isacharprime}{\kern0pt}}\ \isabound{m}\ \isabound{y}{\isachardot}{\kern0pt}\ {\isasymlbrakk}\isaconst{wfcW}\ \isafree{W}\ \isabound{{\isasymDelta}{\isacharprime}{\kern0pt}}{\isacharsemicolon}{\kern0pt}\ {\isasymAnd}\isabound{{\isasymphi}}{\isachardot}{\kern0pt}\ \isavar{{\isasymDelta}}\ {\isasymturnstile}\ \isabound{{\isasymphi}}\ {\isasymLongrightarrow}\ \isabound{{\isasymDelta}{\isacharprime}{\kern0pt}}\ {\isasymturnstile}\ \isabound{{\isasymphi}}{\isacharsemicolon}{\kern0pt}\ \isabound{{\isasymDelta}{\isacharprime}{\kern0pt}}\ {\isasymturnstile}\ \isafree{sMem}\ \isabound{m}\ \isaconst{gml{\isacharunderscore}{\kern0pt}N}{\isacharsemicolon}{\kern0pt}\ \isabound{{\isasymDelta}{\isacharprime}{\kern0pt}}\ {\isasymturnstile}\ \isafree{sMem}\ \isabound{y}\ {\isacharparenleft}{\kern0pt}\isaconst{gml{\isacharunderscore}{\kern0pt}app}\ \isavar{F}\ \isabound{m}{\isacharparenright}{\kern0pt}{\isasymrbrakk}\ {\isasymLongrightarrow}\ \isabound{{\isasymDelta}{\isacharprime}{\kern0pt}}\ {\isasymturnstile}\ \isafree{sMem}\ {\isacharparenleft}{\kern0pt}\isaconst{gml{\isacharunderscore}{\kern0pt}app}\ {\isacharparenleft}{\kern0pt}\isaconst{gml{\isacharunderscore}{\kern0pt}app}\ \isavar{G}\ \isabound{m}{\isacharparenright}{\kern0pt}\ \isabound{y}{\isacharparenright}{\kern0pt}\ {\isacharparenleft}{\kern0pt}\isaconst{gml{\isacharunderscore}{\kern0pt}app}\ \isavar{F}\ {\isacharparenleft}{\kern0pt}\isaconst{gml{\isacharunderscore}{\kern0pt}suc}\ \isabound{m}{\isacharparenright}{\kern0pt}{\isacharparenright}{\kern0pt}{\isacharsemicolon}{\kern0pt}\ \isaconst{wfcW}\ \isafree{W}\ \isavar{{\isasymDelta}{\isadigit{1}}{\isachardot}{\kern0pt}{\isadigit{0}}}{\isacharsemicolon}{\kern0pt}\ {\isasymAnd}\isabound{{\isasymphi}}{\isachardot}{\kern0pt}\ \isavar{{\isasymDelta}}\ {\isasymturnstile}\ \isabound{{\isasymphi}}\ {\isasymLongrightarrow}\ \isavar{{\isasymDelta}{\isadigit{1}}{\isachardot}{\kern0pt}{\isadigit{0}}}\ {\isasymturnstile}\ \isabound{{\isasymphi}}{\isacharsemicolon}{\kern0pt}\ \isavar{{\isasymDelta}{\isadigit{1}}{\isachardot}{\kern0pt}{\isadigit{0}}}\ {\isasymturnstile}\ \isafree{sMem}\ \isavar{n}\ \isaconst{gml{\isacharunderscore}{\kern0pt}N}{\isasymrbrakk}\ {\isasymLongrightarrow}\ \isavar{{\isasymDelta}{\isadigit{1}}{\isachardot}{\kern0pt}{\isadigit{0}}}\ {\isasymturnstile}\ \isaconst{gml{\isacharunderscore}{\kern0pt}un}\ \isavar{F}\ {\isacharparenleft}{\kern0pt}\isaconst{gml{\isacharunderscore}{\kern0pt}R}\ \isavar{F}\ \isavar{z}\ \isavar{G}{\isacharparenright}{\kern0pt}\ \isavar{n}}%
}%
\SNIP{Hybrids-Paper-Statements:thm:gml-rec-suc-0}{%
\isakeywordONE{thm}\isamarkupfalse%
\ gml{\isacharunderscore}{\kern0pt}rec{\isacharunderscore}{\kern0pt}suc%
\isanewline%
}%
\SNIP{Hybrids-Paper-Statements:thm:gml-rec-suc-1}{%
\isa{{\isasymlbrakk}\isaconst{wfcW}\ \isafree{W}\ \isavar{{\isasymDelta}}{\isacharsemicolon}{\kern0pt}\ \isavar{{\isasymDelta}}\ {\isasymturnstile}\ \isafree{sS}\ \isavar{F}{\isacharsemicolon}{\kern0pt}\ \isavar{{\isasymDelta}}\ {\isasymturnstile}\ \isafree{sS}\ \isavar{z}{\isacharsemicolon}{\kern0pt}\ \isavar{{\isasymDelta}}\ {\isasymturnstile}\ \isafree{sS}\ \isavar{G}{\isacharsemicolon}{\kern0pt}\ \isavar{{\isasymDelta}}\ {\isasymturnstile}\ \isafree{sMem}\ \isavar{z}\ {\isacharparenleft}{\kern0pt}\isaconst{gml{\isacharunderscore}{\kern0pt}app}\ \isavar{F}\ \isafree{sEmp}{\isacharparenright}{\kern0pt}{\isacharsemicolon}{\kern0pt}\ {\isasymAnd}\isabound{{\isasymDelta}{\isacharprime}{\kern0pt}}\ \isabound{m}\ \isabound{y}{\isachardot}{\kern0pt}\ {\isasymlbrakk}\isaconst{wfcW}\ \isafree{W}\ \isabound{{\isasymDelta}{\isacharprime}{\kern0pt}}{\isacharsemicolon}{\kern0pt}\ {\isasymAnd}\isabound{{\isasymphi}}{\isachardot}{\kern0pt}\ \isavar{{\isasymDelta}}\ {\isasymturnstile}\ \isabound{{\isasymphi}}\ {\isasymLongrightarrow}\ \isabound{{\isasymDelta}{\isacharprime}{\kern0pt}}\ {\isasymturnstile}\ \isabound{{\isasymphi}}{\isacharsemicolon}{\kern0pt}\ \isabound{{\isasymDelta}{\isacharprime}{\kern0pt}}\ {\isasymturnstile}\ \isafree{sMem}\ \isabound{m}\ \isaconst{gml{\isacharunderscore}{\kern0pt}N}{\isacharsemicolon}{\kern0pt}\ \isabound{{\isasymDelta}{\isacharprime}{\kern0pt}}\ {\isasymturnstile}\ \isafree{sMem}\ \isabound{y}\ {\isacharparenleft}{\kern0pt}\isaconst{gml{\isacharunderscore}{\kern0pt}app}\ \isavar{F}\ \isabound{m}{\isacharparenright}{\kern0pt}{\isasymrbrakk}\ {\isasymLongrightarrow}\ \isabound{{\isasymDelta}{\isacharprime}{\kern0pt}}\ {\isasymturnstile}\ \isafree{sMem}\ {\isacharparenleft}{\kern0pt}\isaconst{gml{\isacharunderscore}{\kern0pt}app}\ {\isacharparenleft}{\kern0pt}\isaconst{gml{\isacharunderscore}{\kern0pt}app}\ \isavar{G}\ \isabound{m}{\isacharparenright}{\kern0pt}\ \isabound{y}{\isacharparenright}{\kern0pt}\ {\isacharparenleft}{\kern0pt}\isaconst{gml{\isacharunderscore}{\kern0pt}app}\ \isavar{F}\ {\isacharparenleft}{\kern0pt}\isaconst{gml{\isacharunderscore}{\kern0pt}suc}\ \isabound{m}{\isacharparenright}{\kern0pt}{\isacharparenright}{\kern0pt}{\isacharsemicolon}{\kern0pt}\ \isavar{{\isasymDelta}}\ {\isasymturnstile}\ \isafree{sMem}\ \isavar{n}\ \isaconst{gml{\isacharunderscore}{\kern0pt}N}{\isasymrbrakk}\ {\isasymLongrightarrow}\ \isavar{{\isasymDelta}}\ {\isasymturnstile}\ \isafree{sEq}\ {\isacharparenleft}{\kern0pt}\isaconst{gml{\isacharunderscore}{\kern0pt}rec}\ \isavar{F}\ \isavar{z}\ \isavar{G}\ {\isacharparenleft}{\kern0pt}\isaconst{gml{\isacharunderscore}{\kern0pt}suc}\ \isavar{n}{\isacharparenright}{\kern0pt}{\isacharparenright}{\kern0pt}\ {\isacharparenleft}{\kern0pt}\isaconst{gml{\isacharunderscore}{\kern0pt}app}\ {\isacharparenleft}{\kern0pt}\isaconst{gml{\isacharunderscore}{\kern0pt}app}\ \isavar{G}\ \isavar{n}{\isacharparenright}{\kern0pt}\ {\isacharparenleft}{\kern0pt}\isaconst{gml{\isacharunderscore}{\kern0pt}rec}\ \isavar{F}\ \isavar{z}\ \isavar{G}\ \isavar{n}{\isacharparenright}{\kern0pt}{\isacharparenright}{\kern0pt}}%
}%
\SNIP{Hybrids-Paper-Statements:thm:gml-rec-zero-0}{%
\isakeywordONE{thm}\isamarkupfalse%
\ gml{\isacharunderscore}{\kern0pt}rec{\isacharunderscore}{\kern0pt}zero%
\isanewline%
}%
\SNIP{Hybrids-Paper-Statements:thm:gml-rec-zero-1}{%
\isa{{\isasymlbrakk}\isaconst{wfcW}\ \isafree{W}\ \isavar{{\isasymDelta}}{\isacharsemicolon}{\kern0pt}\ \isavar{{\isasymDelta}}\ {\isasymturnstile}\ \isafree{sS}\ \isavar{F}{\isacharsemicolon}{\kern0pt}\ \isavar{{\isasymDelta}}\ {\isasymturnstile}\ \isafree{sS}\ \isavar{z}{\isacharsemicolon}{\kern0pt}\ \isavar{{\isasymDelta}}\ {\isasymturnstile}\ \isafree{sS}\ \isavar{G}{\isacharsemicolon}{\kern0pt}\ \isavar{{\isasymDelta}}\ {\isasymturnstile}\ \isafree{sMem}\ \isavar{z}\ {\isacharparenleft}{\kern0pt}\isaconst{gml{\isacharunderscore}{\kern0pt}app}\ \isavar{F}\ \isafree{sEmp}{\isacharparenright}{\kern0pt}{\isacharsemicolon}{\kern0pt}\ {\isasymAnd}\isabound{{\isasymDelta}{\isacharprime}{\kern0pt}}\ \isabound{m}\ \isabound{y}{\isachardot}{\kern0pt}\ {\isasymlbrakk}\isaconst{wfcW}\ \isafree{W}\ \isabound{{\isasymDelta}{\isacharprime}{\kern0pt}}{\isacharsemicolon}{\kern0pt}\ {\isasymAnd}\isabound{{\isasymphi}}{\isachardot}{\kern0pt}\ \isavar{{\isasymDelta}}\ {\isasymturnstile}\ \isabound{{\isasymphi}}\ {\isasymLongrightarrow}\ \isabound{{\isasymDelta}{\isacharprime}{\kern0pt}}\ {\isasymturnstile}\ \isabound{{\isasymphi}}{\isacharsemicolon}{\kern0pt}\ \isabound{{\isasymDelta}{\isacharprime}{\kern0pt}}\ {\isasymturnstile}\ \isafree{sMem}\ \isabound{m}\ \isaconst{gml{\isacharunderscore}{\kern0pt}N}{\isacharsemicolon}{\kern0pt}\ \isabound{{\isasymDelta}{\isacharprime}{\kern0pt}}\ {\isasymturnstile}\ \isafree{sMem}\ \isabound{y}\ {\isacharparenleft}{\kern0pt}\isaconst{gml{\isacharunderscore}{\kern0pt}app}\ \isavar{F}\ \isabound{m}{\isacharparenright}{\kern0pt}{\isasymrbrakk}\ {\isasymLongrightarrow}\ \isabound{{\isasymDelta}{\isacharprime}{\kern0pt}}\ {\isasymturnstile}\ \isafree{sMem}\ {\isacharparenleft}{\kern0pt}\isaconst{gml{\isacharunderscore}{\kern0pt}app}\ {\isacharparenleft}{\kern0pt}\isaconst{gml{\isacharunderscore}{\kern0pt}app}\ \isavar{G}\ \isabound{m}{\isacharparenright}{\kern0pt}\ \isabound{y}{\isacharparenright}{\kern0pt}\ {\isacharparenleft}{\kern0pt}\isaconst{gml{\isacharunderscore}{\kern0pt}app}\ \isavar{F}\ {\isacharparenleft}{\kern0pt}\isaconst{gml{\isacharunderscore}{\kern0pt}suc}\ \isabound{m}{\isacharparenright}{\kern0pt}{\isacharparenright}{\kern0pt}{\isasymrbrakk}\ {\isasymLongrightarrow}\ \isavar{{\isasymDelta}}\ {\isasymturnstile}\ \isafree{sEq}\ {\isacharparenleft}{\kern0pt}\isaconst{gml{\isacharunderscore}{\kern0pt}rec}\ \isavar{F}\ \isavar{z}\ \isavar{G}\ \isafree{sEmp}{\isacharparenright}{\kern0pt}\ \isavar{z}}%
}%
\SNIP{Hybrids-Paper-Statements:thm:gml-ttrec-mem-0}{%
\isakeywordONE{thm}\isamarkupfalse%
\ gml{\isacharunderscore}{\kern0pt}ttrec{\isacharunderscore}{\kern0pt}mem%
\isanewline%
}%
\SNIP{Hybrids-Paper-Statements:thm:gml-ttrec-mem-1}{%
\isa{{\isasymlbrakk}\isaconst{wfcW}\ \isafree{W}\ \isavar{{\isasymDelta}}{\isacharsemicolon}{\kern0pt}\ \isafree{W}\ \isavar{C}{\isacharsemicolon}{\kern0pt}\ \isafree{W}\ \isavar{s}{\isacharsemicolon}{\kern0pt}\ \isavar{{\isasymDelta}}\ {\isasymturnstile}\ \isafree{sS}\ \isavar{z}{\isacharsemicolon}{\kern0pt}\ {\isasymAnd}\isabound{{\isasymDelta}{\isacharprime}{\kern0pt}}\ \isabound{x}{\isachardot}{\kern0pt}\ {\isasymlbrakk}\isaconst{wfcW}\ \isafree{W}\ \isabound{{\isasymDelta}{\isacharprime}{\kern0pt}}{\isacharsemicolon}{\kern0pt}\ {\isasymAnd}\isabound{{\isasymphi}}{\isachardot}{\kern0pt}\ \isavar{{\isasymDelta}}\ {\isasymturnstile}\ \isabound{{\isasymphi}}\ {\isasymLongrightarrow}\ \isabound{{\isasymDelta}{\isacharprime}{\kern0pt}}\ {\isasymturnstile}\ \isabound{{\isasymphi}}{\isacharsemicolon}{\kern0pt}\ \isabound{{\isasymDelta}{\isacharprime}{\kern0pt}}\ {\isasymturnstile}\ \isafree{sS}\ \isabound{x}{\isacharsemicolon}{\kern0pt}\ \isabound{{\isasymDelta}{\isacharprime}{\kern0pt}}\ {\isasymturnstile}\ \isafree{sMem}\ \isabound{x}\ \isaconst{gml{\isacharunderscore}{\kern0pt}N}{\isasymrbrakk}\ {\isasymLongrightarrow}\ \isabound{{\isasymDelta}{\isacharprime}{\kern0pt}}\ {\isasymturnstile}\ \isafree{sS}\ {\isacharparenleft}{\kern0pt}\isaconst{bsub}\ \isabound{x}\ \isavar{C}{\isacharparenright}{\kern0pt}{\isacharsemicolon}{\kern0pt}\ \isavar{{\isasymDelta}}\ {\isasymturnstile}\ \isafree{sMem}\ \isavar{z}\ {\isacharparenleft}{\kern0pt}\isaconst{bsub}\ \isafree{sEmp}\ \isavar{C}{\isacharparenright}{\kern0pt}{\isacharsemicolon}{\kern0pt}\ {\isasymAnd}\isabound{{\isasymDelta}{\isacharprime}{\kern0pt}}\ \isabound{m}\ \isabound{y}{\isachardot}{\kern0pt}\ {\isasymlbrakk}\isaconst{wfcW}\ \isafree{W}\ \isabound{{\isasymDelta}{\isacharprime}{\kern0pt}}{\isacharsemicolon}{\kern0pt}\ {\isasymAnd}\isabound{{\isasymphi}}{\isachardot}{\kern0pt}\ \isavar{{\isasymDelta}}\ {\isasymturnstile}\ \isabound{{\isasymphi}}\ {\isasymLongrightarrow}\ \isabound{{\isasymDelta}{\isacharprime}{\kern0pt}}\ {\isasymturnstile}\ \isabound{{\isasymphi}}{\isacharsemicolon}{\kern0pt}\ \isabound{{\isasymDelta}{\isacharprime}{\kern0pt}}\ {\isasymturnstile}\ \isafree{sMem}\ \isabound{m}\ \isaconst{gml{\isacharunderscore}{\kern0pt}N}{\isacharsemicolon}{\kern0pt}\ \isabound{{\isasymDelta}{\isacharprime}{\kern0pt}}\ {\isasymturnstile}\ \isafree{sS}\ \isabound{y}{\isacharsemicolon}{\kern0pt}\ \isabound{{\isasymDelta}{\isacharprime}{\kern0pt}}\ {\isasymturnstile}\ \isafree{sMem}\ \isabound{y}\ {\isacharparenleft}{\kern0pt}\isaconst{bsub}\ \isabound{m}\ \isavar{C}{\isacharparenright}{\kern0pt}{\isasymrbrakk}\ {\isasymLongrightarrow}\ \isabound{{\isasymDelta}{\isacharprime}{\kern0pt}}\ {\isasymturnstile}\ \isafree{sMem}\ {\isacharparenleft}{\kern0pt}\isaconst{gml{\isacharunderscore}{\kern0pt}s{\isadigit{2}}}\ \isavar{s}\ \isabound{m}\ \isabound{y}{\isacharparenright}{\kern0pt}\ {\isacharparenleft}{\kern0pt}\isaconst{bsub}\ {\isacharparenleft}{\kern0pt}\isaconst{gml{\isacharunderscore}{\kern0pt}suc}\ \isabound{m}{\isacharparenright}{\kern0pt}\ \isavar{C}{\isacharparenright}{\kern0pt}{\isacharsemicolon}{\kern0pt}\ \isavar{{\isasymDelta}}\ {\isasymturnstile}\ \isafree{sMem}\ \isavar{n}\ \isaconst{gml{\isacharunderscore}{\kern0pt}N}{\isasymrbrakk}\ {\isasymLongrightarrow}\ \isavar{{\isasymDelta}}\ {\isasymturnstile}\ \isafree{sMem}\ {\isacharparenleft}{\kern0pt}\isaconst{gml{\isacharunderscore}{\kern0pt}ttrec}\ \isavar{C}\ \isavar{z}\ \isavar{s}\ \isavar{n}{\isacharparenright}{\kern0pt}\ {\isacharparenleft}{\kern0pt}\isaconst{bsub}\ \isavar{n}\ \isavar{C}{\isacharparenright}{\kern0pt}}%
}%
\SNIP{Hybrids-Paper-Statements:thm:gml-ttrec-suc-0}{%
\isakeywordONE{thm}\isamarkupfalse%
\ gml{\isacharunderscore}{\kern0pt}ttrec{\isacharunderscore}{\kern0pt}suc%
\isanewline%
}%
\SNIP{Hybrids-Paper-Statements:thm:gml-ttrec-suc-1}{%
\isa{{\isasymlbrakk}\isaconst{wfcW}\ \isafree{W}\ \isavar{{\isasymDelta}}{\isacharsemicolon}{\kern0pt}\ \isafree{W}\ \isavar{C}{\isacharsemicolon}{\kern0pt}\ \isafree{W}\ \isavar{s}{\isacharsemicolon}{\kern0pt}\ \isavar{{\isasymDelta}}\ {\isasymturnstile}\ \isafree{sS}\ \isavar{z}{\isacharsemicolon}{\kern0pt}\ {\isasymAnd}\isabound{{\isasymDelta}{\isacharprime}{\kern0pt}}\ \isabound{x}{\isachardot}{\kern0pt}\ {\isasymlbrakk}\isaconst{wfcW}\ \isafree{W}\ \isabound{{\isasymDelta}{\isacharprime}{\kern0pt}}{\isacharsemicolon}{\kern0pt}\ {\isasymAnd}\isabound{{\isasymphi}}{\isachardot}{\kern0pt}\ \isavar{{\isasymDelta}}\ {\isasymturnstile}\ \isabound{{\isasymphi}}\ {\isasymLongrightarrow}\ \isabound{{\isasymDelta}{\isacharprime}{\kern0pt}}\ {\isasymturnstile}\ \isabound{{\isasymphi}}{\isacharsemicolon}{\kern0pt}\ \isabound{{\isasymDelta}{\isacharprime}{\kern0pt}}\ {\isasymturnstile}\ \isafree{sS}\ \isabound{x}{\isacharsemicolon}{\kern0pt}\ \isabound{{\isasymDelta}{\isacharprime}{\kern0pt}}\ {\isasymturnstile}\ \isafree{sMem}\ \isabound{x}\ \isaconst{gml{\isacharunderscore}{\kern0pt}N}{\isasymrbrakk}\ {\isasymLongrightarrow}\ \isabound{{\isasymDelta}{\isacharprime}{\kern0pt}}\ {\isasymturnstile}\ \isafree{sS}\ {\isacharparenleft}{\kern0pt}\isaconst{bsub}\ \isabound{x}\ \isavar{C}{\isacharparenright}{\kern0pt}{\isacharsemicolon}{\kern0pt}\ \isavar{{\isasymDelta}}\ {\isasymturnstile}\ \isafree{sMem}\ \isavar{z}\ {\isacharparenleft}{\kern0pt}\isaconst{bsub}\ \isafree{sEmp}\ \isavar{C}{\isacharparenright}{\kern0pt}{\isacharsemicolon}{\kern0pt}\ {\isasymAnd}\isabound{{\isasymDelta}{\isacharprime}{\kern0pt}}\ \isabound{m}\ \isabound{y}{\isachardot}{\kern0pt}\ {\isasymlbrakk}\isaconst{wfcW}\ \isafree{W}\ \isabound{{\isasymDelta}{\isacharprime}{\kern0pt}}{\isacharsemicolon}{\kern0pt}\ {\isasymAnd}\isabound{{\isasymphi}}{\isachardot}{\kern0pt}\ \isavar{{\isasymDelta}}\ {\isasymturnstile}\ \isabound{{\isasymphi}}\ {\isasymLongrightarrow}\ \isabound{{\isasymDelta}{\isacharprime}{\kern0pt}}\ {\isasymturnstile}\ \isabound{{\isasymphi}}{\isacharsemicolon}{\kern0pt}\ \isabound{{\isasymDelta}{\isacharprime}{\kern0pt}}\ {\isasymturnstile}\ \isafree{sMem}\ \isabound{m}\ \isaconst{gml{\isacharunderscore}{\kern0pt}N}{\isacharsemicolon}{\kern0pt}\ \isabound{{\isasymDelta}{\isacharprime}{\kern0pt}}\ {\isasymturnstile}\ \isafree{sS}\ \isabound{y}{\isacharsemicolon}{\kern0pt}\ \isabound{{\isasymDelta}{\isacharprime}{\kern0pt}}\ {\isasymturnstile}\ \isafree{sMem}\ \isabound{y}\ {\isacharparenleft}{\kern0pt}\isaconst{bsub}\ \isabound{m}\ \isavar{C}{\isacharparenright}{\kern0pt}{\isasymrbrakk}\ {\isasymLongrightarrow}\ \isabound{{\isasymDelta}{\isacharprime}{\kern0pt}}\ {\isasymturnstile}\ \isafree{sMem}\ {\isacharparenleft}{\kern0pt}\isaconst{gml{\isacharunderscore}{\kern0pt}s{\isadigit{2}}}\ \isavar{s}\ \isabound{m}\ \isabound{y}{\isacharparenright}{\kern0pt}\ {\isacharparenleft}{\kern0pt}\isaconst{bsub}\ {\isacharparenleft}{\kern0pt}\isaconst{gml{\isacharunderscore}{\kern0pt}suc}\ \isabound{m}{\isacharparenright}{\kern0pt}\ \isavar{C}{\isacharparenright}{\kern0pt}{\isacharsemicolon}{\kern0pt}\ \isavar{{\isasymDelta}}\ {\isasymturnstile}\ \isafree{sMem}\ \isavar{n}\ \isaconst{gml{\isacharunderscore}{\kern0pt}N}{\isasymrbrakk}\ {\isasymLongrightarrow}\ \isavar{{\isasymDelta}}\ {\isasymturnstile}\ \isafree{sEq}\ {\isacharparenleft}{\kern0pt}\isaconst{gml{\isacharunderscore}{\kern0pt}ttrec}\ \isavar{C}\ \isavar{z}\ \isavar{s}\ {\isacharparenleft}{\kern0pt}\isaconst{gml{\isacharunderscore}{\kern0pt}suc}\ \isavar{n}{\isacharparenright}{\kern0pt}{\isacharparenright}{\kern0pt}\ {\isacharparenleft}{\kern0pt}\isaconst{gml{\isacharunderscore}{\kern0pt}s{\isadigit{2}}}\ \isavar{s}\ \isavar{n}\ {\isacharparenleft}{\kern0pt}\isaconst{gml{\isacharunderscore}{\kern0pt}ttrec}\ \isavar{C}\ \isavar{z}\ \isavar{s}\ \isavar{n}{\isacharparenright}{\kern0pt}{\isacharparenright}{\kern0pt}}%
}%
\SNIP{Hybrids-Paper-Statements:thm:gml-ttrec-zero-0}{%
\isakeywordONE{thm}\isamarkupfalse%
\ gml{\isacharunderscore}{\kern0pt}ttrec{\isacharunderscore}{\kern0pt}zero%
\isanewline%
}%
\SNIP{Hybrids-Paper-Statements:thm:gml-ttrec-zero-1}{%
\isa{{\isasymlbrakk}\isaconst{wfcW}\ \isafree{W}\ \isavar{{\isasymDelta}}{\isacharsemicolon}{\kern0pt}\ \isafree{W}\ \isavar{C}{\isacharsemicolon}{\kern0pt}\ \isafree{W}\ \isavar{s}{\isacharsemicolon}{\kern0pt}\ \isavar{{\isasymDelta}}\ {\isasymturnstile}\ \isafree{sS}\ \isavar{z}{\isacharsemicolon}{\kern0pt}\ {\isasymAnd}\isabound{{\isasymDelta}{\isacharprime}{\kern0pt}}\ \isabound{x}{\isachardot}{\kern0pt}\ {\isasymlbrakk}\isaconst{wfcW}\ \isafree{W}\ \isabound{{\isasymDelta}{\isacharprime}{\kern0pt}}{\isacharsemicolon}{\kern0pt}\ {\isasymAnd}\isabound{{\isasymphi}}{\isachardot}{\kern0pt}\ \isavar{{\isasymDelta}}\ {\isasymturnstile}\ \isabound{{\isasymphi}}\ {\isasymLongrightarrow}\ \isabound{{\isasymDelta}{\isacharprime}{\kern0pt}}\ {\isasymturnstile}\ \isabound{{\isasymphi}}{\isacharsemicolon}{\kern0pt}\ \isabound{{\isasymDelta}{\isacharprime}{\kern0pt}}\ {\isasymturnstile}\ \isafree{sS}\ \isabound{x}{\isacharsemicolon}{\kern0pt}\ \isabound{{\isasymDelta}{\isacharprime}{\kern0pt}}\ {\isasymturnstile}\ \isafree{sMem}\ \isabound{x}\ \isaconst{gml{\isacharunderscore}{\kern0pt}N}{\isasymrbrakk}\ {\isasymLongrightarrow}\ \isabound{{\isasymDelta}{\isacharprime}{\kern0pt}}\ {\isasymturnstile}\ \isafree{sS}\ {\isacharparenleft}{\kern0pt}\isaconst{bsub}\ \isabound{x}\ \isavar{C}{\isacharparenright}{\kern0pt}{\isacharsemicolon}{\kern0pt}\ \isavar{{\isasymDelta}}\ {\isasymturnstile}\ \isafree{sMem}\ \isavar{z}\ {\isacharparenleft}{\kern0pt}\isaconst{bsub}\ \isafree{sEmp}\ \isavar{C}{\isacharparenright}{\kern0pt}{\isacharsemicolon}{\kern0pt}\ {\isasymAnd}\isabound{{\isasymDelta}{\isacharprime}{\kern0pt}}\ \isabound{m}\ \isabound{y}{\isachardot}{\kern0pt}\ {\isasymlbrakk}\isaconst{wfcW}\ \isafree{W}\ \isabound{{\isasymDelta}{\isacharprime}{\kern0pt}}{\isacharsemicolon}{\kern0pt}\ {\isasymAnd}\isabound{{\isasymphi}}{\isachardot}{\kern0pt}\ \isavar{{\isasymDelta}}\ {\isasymturnstile}\ \isabound{{\isasymphi}}\ {\isasymLongrightarrow}\ \isabound{{\isasymDelta}{\isacharprime}{\kern0pt}}\ {\isasymturnstile}\ \isabound{{\isasymphi}}{\isacharsemicolon}{\kern0pt}\ \isabound{{\isasymDelta}{\isacharprime}{\kern0pt}}\ {\isasymturnstile}\ \isafree{sMem}\ \isabound{m}\ \isaconst{gml{\isacharunderscore}{\kern0pt}N}{\isacharsemicolon}{\kern0pt}\ \isabound{{\isasymDelta}{\isacharprime}{\kern0pt}}\ {\isasymturnstile}\ \isafree{sS}\ \isabound{y}{\isacharsemicolon}{\kern0pt}\ \isabound{{\isasymDelta}{\isacharprime}{\kern0pt}}\ {\isasymturnstile}\ \isafree{sMem}\ \isabound{y}\ {\isacharparenleft}{\kern0pt}\isaconst{bsub}\ \isabound{m}\ \isavar{C}{\isacharparenright}{\kern0pt}{\isasymrbrakk}\ {\isasymLongrightarrow}\ \isabound{{\isasymDelta}{\isacharprime}{\kern0pt}}\ {\isasymturnstile}\ \isafree{sMem}\ {\isacharparenleft}{\kern0pt}\isaconst{gml{\isacharunderscore}{\kern0pt}s{\isadigit{2}}}\ \isavar{s}\ \isabound{m}\ \isabound{y}{\isacharparenright}{\kern0pt}\ {\isacharparenleft}{\kern0pt}\isaconst{bsub}\ {\isacharparenleft}{\kern0pt}\isaconst{gml{\isacharunderscore}{\kern0pt}suc}\ \isabound{m}{\isacharparenright}{\kern0pt}\ \isavar{C}{\isacharparenright}{\kern0pt}{\isasymrbrakk}\ {\isasymLongrightarrow}\ \isavar{{\isasymDelta}}\ {\isasymturnstile}\ \isafree{sEq}\ {\isacharparenleft}{\kern0pt}\isaconst{gml{\isacharunderscore}{\kern0pt}ttrec}\ \isavar{C}\ \isavar{z}\ \isavar{s}\ \isafree{sEmp}{\isacharparenright}{\kern0pt}\ \isavar{z}}%
}%
\SNIP{Hybrids-Paper-Statements:thm:gml-uB0-W-0}{%
\isakeywordONE{thm}\isamarkupfalse%
\ gml{\isacharunderscore}{\kern0pt}uB{\isadigit{0}}{\isacharunderscore}{\kern0pt}W%
\isanewline%
}%
\SNIP{Hybrids-Paper-Statements:thm:gml-uB0-W-1}{%
\isa{\isaconst{wfcW}\ \isafree{W}\ \isaconst{gml{\isacharunderscore}{\kern0pt}uB{\isadigit{0}}}}%
}%
\SNIP{Hybrids-Paper-Statements:thm:gml-ui-nat-0}{%
\isakeywordONE{thm}\isamarkupfalse%
\ gml{\isacharunderscore}{\kern0pt}ui{\isacharunderscore}{\kern0pt}nat%
\isanewline%
}%
\SNIP{Hybrids-Paper-Statements:thm:gml-ui-nat-1}{%
\isa{{\isasymlbrakk}\isaconst{wfcW}\ \isafree{W}\ \isavar{{\isasymDelta}}{\isacharsemicolon}{\kern0pt}\ {\isasymAnd}\isabound{{\isasymphi}}{\isachardot}{\kern0pt}\ \isaconst{gml{\isacharunderscore}{\kern0pt}uB{\isadigit{0}}}\ {\isasymturnstile}\ \isabound{{\isasymphi}}\ {\isasymLongrightarrow}\ \isavar{{\isasymDelta}}\ {\isasymturnstile}\ \isabound{{\isasymphi}}{\isasymrbrakk}\ {\isasymLongrightarrow}\ \isavar{{\isasymDelta}}\ {\isasymturnstile}\ \isafree{sMem}\ \isaconst{gml{\isacharunderscore}{\kern0pt}N}\ \isactrlbold v\isactrlsub {\isadigit{0}}}%
}%
\SNIP{Hybrids-Paper-Statements:thm:gml-ui-pi-0}{%
\isakeywordONE{thm}\isamarkupfalse%
\ gml{\isacharunderscore}{\kern0pt}ui{\isacharunderscore}{\kern0pt}pi%
\isanewline%
}%
\SNIP{Hybrids-Paper-Statements:thm:gml-ui-pi-1}{%
\isa{{\isasymlbrakk}\isaconst{wfcW}\ \isafree{W}\ \isavar{{\isasymDelta}}{\isacharsemicolon}{\kern0pt}\ {\isasymAnd}\isabound{{\isasymphi}}{\isachardot}{\kern0pt}\ \isaconst{gml{\isacharunderscore}{\kern0pt}uB{\isadigit{0}}}\ {\isasymturnstile}\ \isabound{{\isasymphi}}\ {\isasymLongrightarrow}\ \isavar{{\isasymDelta}}\ {\isasymturnstile}\ \isabound{{\isasymphi}}{\isacharsemicolon}{\kern0pt}\ \isavar{{\isasymDelta}}\ {\isasymturnstile}\ \isafree{sMem}\ \isavar{a}\ \isactrlbold v\isactrlsub {\isadigit{0}}{\isacharsemicolon}{\kern0pt}\ \isafree{W}\ \isavar{b}{\isacharsemicolon}{\kern0pt}\ {\isasymAnd}\isabound{{\isasymDelta}{\isacharprime}{\kern0pt}}\ \isabound{x}{\isachardot}{\kern0pt}\ {\isasymlbrakk}\isaconst{wfcW}\ \isafree{W}\ \isabound{{\isasymDelta}{\isacharprime}{\kern0pt}}{\isacharsemicolon}{\kern0pt}\ {\isasymAnd}\isabound{{\isasymphi}}{\isachardot}{\kern0pt}\ \isavar{{\isasymDelta}}\ {\isasymturnstile}\ \isabound{{\isasymphi}}\ {\isasymLongrightarrow}\ \isabound{{\isasymDelta}{\isacharprime}{\kern0pt}}\ {\isasymturnstile}\ \isabound{{\isasymphi}}{\isacharsemicolon}{\kern0pt}\ \isabound{{\isasymDelta}{\isacharprime}{\kern0pt}}\ {\isasymturnstile}\ \isafree{sS}\ \isabound{x}{\isacharsemicolon}{\kern0pt}\ \isabound{{\isasymDelta}{\isacharprime}{\kern0pt}}\ {\isasymturnstile}\ \isafree{sMem}\ \isabound{x}\ \isavar{a}{\isasymrbrakk}\ {\isasymLongrightarrow}\ \isabound{{\isasymDelta}{\isacharprime}{\kern0pt}}\ {\isasymturnstile}\ \isafree{sMem}\ {\isacharparenleft}{\kern0pt}\isaconst{bsub}\ \isabound{x}\ \isavar{b}{\isacharparenright}{\kern0pt}\ \isactrlbold v\isactrlsub {\isadigit{0}}{\isasymrbrakk}\ {\isasymLongrightarrow}\ \isavar{{\isasymDelta}}\ {\isasymturnstile}\ \isafree{sMem}\ {\isacharparenleft}{\kern0pt}\isaconst{gml{\isacharunderscore}{\kern0pt}pi}\ \isavar{a}\ \isavar{b}{\isacharparenright}{\kern0pt}\ \isactrlbold v\isactrlsub {\isadigit{0}}}%
}%
\SNIP{Hybrids-Paper-Statements:thm:gml-unv-N-0}{%
\isakeywordONE{thm}\isamarkupfalse%
\ gml{\isacharunderscore}{\kern0pt}unv{\isacharunderscore}{\kern0pt}N%
\isanewline%
}%
\SNIP{Hybrids-Paper-Statements:thm:gml-unv-N-1}{%
\isa{{\isasymlbrakk}\isaconst{wfcW}\ \isafree{W}\ \isavar{{\isasymDelta}}{\isacharsemicolon}{\kern0pt}\ \isavar{{\isasymDelta}}\ {\isasymturnstile}\ \isafree{sS}\ \isavar{u}{\isacharsemicolon}{\kern0pt}\ \isavar{{\isasymDelta}}\ {\isasymturnstile}\ \isaconst{gml{\isacharunderscore}{\kern0pt}Univ{\isadigit{0}}}\ \isavar{u}{\isasymrbrakk}\ {\isasymLongrightarrow}\ \isavar{{\isasymDelta}}\ {\isasymturnstile}\ \isafree{sMem}\ \isaconst{gml{\isacharunderscore}{\kern0pt}N}\ \isavar{u}}%
}%
\SNIP{Hybrids-Paper-Statements:thm:gml-usets-El-closed-0}{%
\isakeywordONE{thm}\isamarkupfalse%
\ gml{\isacharunderscore}{\kern0pt}usets{\isacharunderscore}{\kern0pt}El{\isacharunderscore}{\kern0pt}closed%
\isanewline%
}%
\SNIP{Hybrids-Paper-Statements:thm:gml-usets-El-closed-1}{%
\isa{{\isasymlbrakk}\isaconst{gml{\isacharunderscore}{\kern0pt}uder}\ {\isacharparenleft}{\kern0pt}\isaconst{gmluJEl}\ {\isacharbrackleft}{\kern0pt}{\isacharbrackright}{\kern0pt}\ \isavar{a}\ \isavar{A}{\isacharparenright}{\kern0pt}{\isacharsemicolon}{\kern0pt}\ \isaconst{wfcW}\ \isafree{W}\ \isavar{{\isasymDelta}}{\isacharsemicolon}{\kern0pt}\ {\isasymAnd}\isabound{{\isasymphi}}{\isachardot}{\kern0pt}\ \isaconst{gml{\isacharunderscore}{\kern0pt}uB{\isadigit{0}}}\ {\isasymturnstile}\ \isabound{{\isasymphi}}\ {\isasymLongrightarrow}\ \isavar{{\isasymDelta}}\ {\isasymturnstile}\ \isabound{{\isasymphi}}{\isasymrbrakk}\ {\isasymLongrightarrow}\ \isavar{{\isasymDelta}}\ {\isasymturnstile}\ \isafree{sS}\ {\isacharparenleft}{\kern0pt}\isaconst{gmlUI{\isachardot}{\kern0pt}gml{\isacharunderscore}{\kern0pt}ucT}\ \isaconst{trmVar}\ \isactrlbold v\isactrlsub {\isadigit{0}}\ \isavar{A}{\isacharparenright}{\kern0pt}\isasep\isanewline%
}%
\SNIP{Hybrids-Paper-Statements:thm:gml-usets-El-closed-2}{%
{\isasymlbrakk}\isaconst{gml{\isacharunderscore}{\kern0pt}uder}\ {\isacharparenleft}{\kern0pt}\isaconst{gmluJEl}\ {\isacharbrackleft}{\kern0pt}{\isacharbrackright}{\kern0pt}\ \isavar{a}\ \isavar{A}{\isacharparenright}{\kern0pt}{\isacharsemicolon}{\kern0pt}\ \isaconst{wfcW}\ \isafree{W}\ \isavar{{\isasymDelta}}{\isacharsemicolon}{\kern0pt}\ {\isasymAnd}\isabound{{\isasymphi}}{\isachardot}{\kern0pt}\ \isaconst{gml{\isacharunderscore}{\kern0pt}uB{\isadigit{0}}}\ {\isasymturnstile}\ \isabound{{\isasymphi}}\ {\isasymLongrightarrow}\ \isavar{{\isasymDelta}}\ {\isasymturnstile}\ \isabound{{\isasymphi}}{\isasymrbrakk}\ {\isasymLongrightarrow}\ \isavar{{\isasymDelta}}\ {\isasymturnstile}\ \isafree{sMem}\ {\isacharparenleft}{\kern0pt}\isaconst{gmlUI{\isachardot}{\kern0pt}gml{\isacharunderscore}{\kern0pt}ucO}\ \isaconst{trmVar}\ \isactrlbold v\isactrlsub {\isadigit{0}}\ \isavar{a}{\isacharparenright}{\kern0pt}\ {\isacharparenleft}{\kern0pt}\isaconst{gmlUI{\isachardot}{\kern0pt}gml{\isacharunderscore}{\kern0pt}ucT}\ \isaconst{trmVar}\ \isactrlbold v\isactrlsub {\isadigit{0}}\ \isavar{A}{\isacharparenright}{\kern0pt}}%
}%
\SNIP{Hybrids-Paper-Statements:thm:gpg-sepN-eq-dec-0}{%
\isakeywordONE{thm}\isamarkupfalse%
\ gpg{\isacharunderscore}{\kern0pt}sepN{\isacharunderscore}{\kern0pt}eq{\isacharunderscore}{\kern0pt}dec%
\isanewline%
}%
\SNIP{Hybrids-Paper-Statements:thm:gpg-sepN-eq-dec-1}{%
\isa{{\isasymlbrakk}\isaconst{wfcW}\ \isafree{W}\ \isavar{{\isasymDelta}}{\isacharsemicolon}{\kern0pt}\ \isafree{W}\ \isavar{f}{\isacharsemicolon}{\kern0pt}\ {\isasymAnd}\isabound{{\isasymDelta}{\isacharprime}{\kern0pt}}\ \isabound{x}{\isachardot}{\kern0pt}\ {\isasymlbrakk}\isaconst{wfcW}\ \isafree{W}\ \isabound{{\isasymDelta}{\isacharprime}{\kern0pt}}{\isacharsemicolon}{\kern0pt}\ {\isasymAnd}\isabound{{\isasymphi}}{\isachardot}{\kern0pt}\ \isavar{{\isasymDelta}}\ {\isasymturnstile}\ \isabound{{\isasymphi}}\ {\isasymLongrightarrow}\ \isabound{{\isasymDelta}{\isacharprime}{\kern0pt}}\ {\isasymturnstile}\ \isabound{{\isasymphi}}{\isacharsemicolon}{\kern0pt}\ \isabound{{\isasymDelta}{\isacharprime}{\kern0pt}}\ {\isasymturnstile}\ \isafree{sS}\ \isabound{x}{\isacharsemicolon}{\kern0pt}\ \isabound{{\isasymDelta}{\isacharprime}{\kern0pt}}\ {\isasymturnstile}\ \isafree{sMem}\ \isabound{x}\ \isaconst{gml{\isacharunderscore}{\kern0pt}N}{\isasymrbrakk}\ {\isasymLongrightarrow}\ \isabound{{\isasymDelta}{\isacharprime}{\kern0pt}}\ {\isasymturnstile}\ \isavar{f}\ \isactrlbold {\isasymcdot}\ \isabound{x}\ \isactrlbold B{\isasymrbrakk}\ {\isasymLongrightarrow}\ \isavar{{\isasymDelta}}\ {\isasymturnstile}\ \isafree{sS}\ {\isacharparenleft}{\kern0pt}\isafree{sSep}\ \isaconst{gml{\isacharunderscore}{\kern0pt}N}\ \isavar{f}{\isacharparenright}{\kern0pt}\isasep\isanewline%
}%
\SNIP{Hybrids-Paper-Statements:thm:gpg-sepN-eq-dec-2}{%
{\isasymlbrakk}\isaconst{wfcW}\ \isafree{W}\ \isavar{{\isasymDelta}}{\isacharsemicolon}{\kern0pt}\ \isafree{W}\ \isavar{f}{\isacharsemicolon}{\kern0pt}\ {\isasymAnd}\isabound{{\isasymDelta}{\isacharprime}{\kern0pt}}\ \isabound{x}{\isachardot}{\kern0pt}\ {\isasymlbrakk}\isaconst{wfcW}\ \isafree{W}\ \isabound{{\isasymDelta}{\isacharprime}{\kern0pt}}{\isacharsemicolon}{\kern0pt}\ {\isasymAnd}\isabound{{\isasymphi}}{\isachardot}{\kern0pt}\ \isavar{{\isasymDelta}}\ {\isasymturnstile}\ \isabound{{\isasymphi}}\ {\isasymLongrightarrow}\ \isabound{{\isasymDelta}{\isacharprime}{\kern0pt}}\ {\isasymturnstile}\ \isabound{{\isasymphi}}{\isacharsemicolon}{\kern0pt}\ \isabound{{\isasymDelta}{\isacharprime}{\kern0pt}}\ {\isasymturnstile}\ \isafree{sS}\ \isabound{x}{\isacharsemicolon}{\kern0pt}\ \isabound{{\isasymDelta}{\isacharprime}{\kern0pt}}\ {\isasymturnstile}\ \isafree{sMem}\ \isabound{x}\ \isaconst{gml{\isacharunderscore}{\kern0pt}N}{\isasymrbrakk}\ {\isasymLongrightarrow}\ \isabound{{\isasymDelta}{\isacharprime}{\kern0pt}}\ {\isasymturnstile}\ \isavar{f}\ \isactrlbold {\isasymcdot}\ \isabound{x}\ \isactrlbold B{\isasymrbrakk}\ {\isasymLongrightarrow}\ \isavar{{\isasymDelta}}\ {\isasymturnstile}\ \isafree{sEq}\ {\isacharparenleft}{\kern0pt}\isafree{sSep}\ \isaconst{gml{\isacharunderscore}{\kern0pt}N}\ \isavar{f}{\isacharparenright}{\kern0pt}\ \isaconst{gml{\isacharunderscore}{\kern0pt}N}\ \isactrlbold B}%
}%
\SNIP{Hybrids-Paper-Statements:context:gml-pib+2-0}{%
\isakeywordONE{context}\isamarkupfalse%
\ gml{\isacharunderscore}{\kern0pt}pib%
}%
\SNIP{Hybrids-Paper-Statements:thm:gml-Univ0-pure-0}{%
\isakeywordONE{thm}\isamarkupfalse%
\ gml{\isacharunderscore}{\kern0pt}Univ{\isadigit{0}}{\isacharunderscore}{\kern0pt}pure%
\isanewline%
}%
\SNIP{Hybrids-Paper-Statements:thm:gml-Univ0-pure-1}{%
\isa{\isaconst{pure{\isacharunderscore}{\kern0pt}fm}\ {\isacharparenleft}{\kern0pt}\isaconst{Suc}\ {\isadigit{0}}{\isacharparenright}{\kern0pt}\ {\isacharparenleft}{\kern0pt}\isaconst{gml{\isacharunderscore}{\kern0pt}Univ{\isadigit{0}}}\ \isactrlbold v\isactrlsub {\isadigit{0}}{\isacharparenright}{\kern0pt}}%
}%
\SNIP{Hybrids-Paper-Statements:thm:gml-app-cong-0}{%
\isakeywordONE{thm}\isamarkupfalse%
\ gml{\isacharunderscore}{\kern0pt}app{\isacharunderscore}{\kern0pt}cong%
\isanewline%
}%
\SNIP{Hybrids-Paper-Statements:thm:gml-app-cong-1}{%
\isa{{\isasymlbrakk}\isavar{{\isasymDelta}}\ {\isasymturnstile}\ \isafree{sEq}\ \isavar{f}\ \isavar{f{\isacharprime}{\kern0pt}}{\isacharsemicolon}{\kern0pt}\ \isavar{{\isasymDelta}}\ {\isasymturnstile}\ \isafree{sEq}\ \isavar{x}\ \isavar{x{\isacharprime}{\kern0pt}}{\isacharsemicolon}{\kern0pt}\ \isavar{{\isasymDelta}}\ {\isasymturnstile}\ \isafree{sS}\ {\isacharparenleft}{\kern0pt}\isaconst{gml{\isacharunderscore}{\kern0pt}app}\ \isavar{f}\ \isavar{x}{\isacharparenright}{\kern0pt}{\isasymrbrakk}\ {\isasymLongrightarrow}\ \isavar{{\isasymDelta}}\ {\isasymturnstile}\ \isafree{sEq}\ {\isacharparenleft}{\kern0pt}\isaconst{gml{\isacharunderscore}{\kern0pt}app}\ \isavar{f}\ \isavar{x}{\isacharparenright}{\kern0pt}\ {\isacharparenleft}{\kern0pt}\isaconst{gml{\isacharunderscore}{\kern0pt}app}\ \isavar{f{\isacharprime}{\kern0pt}}\ \isavar{x{\isacharprime}{\kern0pt}}{\isacharparenright}{\kern0pt}}%
}%
\SNIP{Hybrids-Paper-Statements:thm:gml-app-mem-0}{%
\isakeywordONE{thm}\isamarkupfalse%
\ gml{\isacharunderscore}{\kern0pt}app{\isacharunderscore}{\kern0pt}mem%
\isanewline%
}%
\SNIP{Hybrids-Paper-Statements:thm:gml-app-mem-1}{%
\isa{{\isasymlbrakk}\isaconst{wfcW}\ \isafree{W}\ \isavar{{\isasymDelta}}{\isacharsemicolon}{\kern0pt}\ \isavar{{\isasymDelta}}\ {\isasymturnstile}\ \isafree{sS}\ \isavar{a}{\isacharsemicolon}{\kern0pt}\ \isafree{W}\ \isavar{b}{\isacharsemicolon}{\kern0pt}\ {\isasymAnd}\isabound{{\isasymDelta}{\isacharprime}{\kern0pt}}\ \isabound{x}{\isachardot}{\kern0pt}\ {\isasymlbrakk}\isaconst{wfcW}\ \isafree{W}\ \isabound{{\isasymDelta}{\isacharprime}{\kern0pt}}{\isacharsemicolon}{\kern0pt}\ {\isasymAnd}\isabound{{\isasymphi}}{\isachardot}{\kern0pt}\ \isavar{{\isasymDelta}}\ {\isasymturnstile}\ \isabound{{\isasymphi}}\ {\isasymLongrightarrow}\ \isabound{{\isasymDelta}{\isacharprime}{\kern0pt}}\ {\isasymturnstile}\ \isabound{{\isasymphi}}{\isacharsemicolon}{\kern0pt}\ \isabound{{\isasymDelta}{\isacharprime}{\kern0pt}}\ {\isasymturnstile}\ \isafree{sS}\ \isabound{x}{\isacharsemicolon}{\kern0pt}\ \isabound{{\isasymDelta}{\isacharprime}{\kern0pt}}\ {\isasymturnstile}\ \isafree{sMem}\ \isabound{x}\ \isavar{a}{\isasymrbrakk}\ {\isasymLongrightarrow}\ \isabound{{\isasymDelta}{\isacharprime}{\kern0pt}}\ {\isasymturnstile}\ \isafree{sS}\ {\isacharparenleft}{\kern0pt}\isaconst{bsub}\ \isabound{x}\ \isavar{b}{\isacharparenright}{\kern0pt}{\isacharsemicolon}{\kern0pt}\ \isavar{{\isasymDelta}}\ {\isasymturnstile}\ \isafree{sMem}\ \isavar{f}\ {\isacharparenleft}{\kern0pt}\isaconst{gml{\isacharunderscore}{\kern0pt}pi}\ \isavar{a}\ \isavar{b}{\isacharparenright}{\kern0pt}{\isacharsemicolon}{\kern0pt}\ \isavar{{\isasymDelta}}\ {\isasymturnstile}\ \isafree{sS}\ \isavar{x}{\isacharsemicolon}{\kern0pt}\ \isavar{{\isasymDelta}}\ {\isasymturnstile}\ \isafree{sMem}\ \isavar{x}\ \isavar{a}{\isasymrbrakk}\ {\isasymLongrightarrow}\ \isavar{{\isasymDelta}}\ {\isasymturnstile}\ \isafree{sMem}\ {\isacharparenleft}{\kern0pt}\isaconst{gml{\isacharunderscore}{\kern0pt}app}\ \isavar{f}\ \isavar{x}{\isacharparenright}{\kern0pt}\ {\isacharparenleft}{\kern0pt}\isaconst{bsub}\ \isavar{x}\ \isavar{b}{\isacharparenright}{\kern0pt}}%
}%
\SNIP{Hybrids-Paper-Statements:thm:gml-app-val-0}{%
\isakeywordONE{thm}\isamarkupfalse%
\ gml{\isacharunderscore}{\kern0pt}app{\isacharunderscore}{\kern0pt}val%
\isanewline%
}%
\SNIP{Hybrids-Paper-Statements:thm:gml-app-val-1}{%
\isa{{\isasymlbrakk}\isaconst{wfcW}\ \isafree{W}\ \isavar{{\isasymDelta}}{\isacharsemicolon}{\kern0pt}\ \isavar{{\isasymDelta}}\ {\isasymturnstile}\ \isafree{sS}\ \isavar{f}{\isacharsemicolon}{\kern0pt}\ \isavar{{\isasymDelta}}\ {\isasymturnstile}\ \isaconst{gml{\isacharunderscore}{\kern0pt}fun}\ \isavar{a}\ \isavar{f}{\isacharsemicolon}{\kern0pt}\ \isavar{{\isasymDelta}}\ {\isasymturnstile}\ \isafree{sMem}\ \isavar{x}\ \isavar{a}{\isacharsemicolon}{\kern0pt}\ \isavar{{\isasymDelta}}\ {\isasymturnstile}\ \isafree{sS}\ \isavar{x}{\isacharsemicolon}{\kern0pt}\ \isavar{{\isasymDelta}}\ {\isasymturnstile}\ \isafree{sMem}\ \isavar{y}\ {\isacharparenleft}{\kern0pt}\isaconst{gml{\isacharunderscore}{\kern0pt}uu}\ \isavar{f}{\isacharparenright}{\kern0pt}{\isacharsemicolon}{\kern0pt}\ \isavar{{\isasymDelta}}\ {\isasymturnstile}\ \isafree{sMem}\ {\isacharparenleft}{\kern0pt}\isaconst{gml{\isacharunderscore}{\kern0pt}kp}\ \isavar{x}\ \isavar{y}{\isacharparenright}{\kern0pt}\ \isavar{f}{\isasymrbrakk}\ {\isasymLongrightarrow}\ \isavar{{\isasymDelta}}\ {\isasymturnstile}\ \isafree{sEq}\ {\isacharparenleft}{\kern0pt}\isaconst{gml{\isacharunderscore}{\kern0pt}app}\ \isavar{f}\ \isavar{x}{\isacharparenright}{\kern0pt}\ \isavar{y}}%
}%
\SNIP{Hybrids-Paper-Statements:thm:gml-ballB-0}{%
\isakeywordONE{thm}\isamarkupfalse%
\ gml{\isacharunderscore}{\kern0pt}ballB%
\isanewline%
}%
\SNIP{Hybrids-Paper-Statements:thm:gml-ballB-1}{%
\isa{{\isasymlbrakk}\isaconst{wfcW}\ \isafree{W}\ \isavar{{\isasymDelta}}{\isacharsemicolon}{\kern0pt}\ \isavar{{\isasymDelta}}\ {\isasymturnstile}\ \isafree{sS}\ \isavar{a}{\isacharsemicolon}{\kern0pt}\ \isafree{W}\ \isavar{c}{\isacharsemicolon}{\kern0pt}\ {\isasymAnd}\isabound{{\isasymDelta}{\isacharprime}{\kern0pt}}\ \isabound{x}{\isachardot}{\kern0pt}\ {\isasymlbrakk}\isaconst{wfcW}\ \isafree{W}\ \isabound{{\isasymDelta}{\isacharprime}{\kern0pt}}{\isacharsemicolon}{\kern0pt}\ {\isasymAnd}\isabound{{\isasymphi}}{\isachardot}{\kern0pt}\ \isavar{{\isasymDelta}}\ {\isasymturnstile}\ \isabound{{\isasymphi}}\ {\isasymLongrightarrow}\ \isabound{{\isasymDelta}{\isacharprime}{\kern0pt}}\ {\isasymturnstile}\ \isabound{{\isasymphi}}{\isacharsemicolon}{\kern0pt}\ \isabound{{\isasymDelta}{\isacharprime}{\kern0pt}}\ {\isasymturnstile}\ \isafree{sS}\ \isabound{x}{\isacharsemicolon}{\kern0pt}\ \isabound{{\isasymDelta}{\isacharprime}{\kern0pt}}\ {\isasymturnstile}\ \isafree{sMem}\ \isabound{x}\ \isavar{a}{\isasymrbrakk}\ {\isasymLongrightarrow}\ \isabound{{\isasymDelta}{\isacharprime}{\kern0pt}}\ {\isasymturnstile}\ \isaconst{bsub}\ \isabound{x}\ \isavar{c}\ \isactrlbold B{\isasymrbrakk}\ {\isasymLongrightarrow}\ \isavar{{\isasymDelta}}\ {\isasymturnstile}\ \isaconst{sBall}\ \isavar{a}\ {\isacharparenleft}{\kern0pt}\isactrlbold {\isasymlambda}\isavar{c}{\isacharparenright}{\kern0pt}\ \isactrlbold B}%
}%
\SNIP{Hybrids-Paper-Statements:thm:gml-ball-transfer-0}{%
\isakeywordONE{thm}\isamarkupfalse%
\ gml{\isacharunderscore}{\kern0pt}ball{\isacharunderscore}{\kern0pt}transfer%
\isanewline%
}%
\SNIP{Hybrids-Paper-Statements:thm:gml-ball-transfer-1}{%
\isa{{\isasymlbrakk}\isaconst{wfcW}\ \isafree{W}\ \isavar{{\isasymDelta}}{\isacharsemicolon}{\kern0pt}\ \isavar{{\isasymDelta}}\ {\isasymturnstile}\ \isafree{sS}\ \isavar{a{\isacharprime}{\kern0pt}}{\isacharsemicolon}{\kern0pt}\ \isavar{{\isasymDelta}}\ {\isasymturnstile}\ \isafree{sEq}\ \isavar{a}\ \isavar{a{\isacharprime}{\kern0pt}}{\isacharsemicolon}{\kern0pt}\ \isafree{W}\ \isavar{c}{\isacharsemicolon}{\kern0pt}\ \isavar{{\isasymDelta}}\ {\isasymturnstile}\ \isaconst{sBall}\ \isavar{a}\ {\isacharparenleft}{\kern0pt}\isactrlbold {\isasymlambda}\isavar{c}{\isacharparenright}{\kern0pt}{\isasymrbrakk}\ {\isasymLongrightarrow}\ \isavar{{\isasymDelta}}\ {\isasymturnstile}\ \isaconst{sBall}\ \isavar{a{\isacharprime}{\kern0pt}}\ {\isacharparenleft}{\kern0pt}\isactrlbold {\isasymlambda}\isavar{c}{\isacharparenright}{\kern0pt}}%
}%
\SNIP{Hybrids-Paper-Statements:thm:gml-betaE-0}{%
\isakeywordONE{thm}\isamarkupfalse%
\ gml{\isacharunderscore}{\kern0pt}betaE%
\isanewline%
}%
\SNIP{Hybrids-Paper-Statements:thm:gml-betaE-1}{%
\isa{{\isasymlbrakk}\isafree{W}\ \isavar{x}{\isacharsemicolon}{\kern0pt}\ \isavar{{\isasymDelta}}\ {\isasymturnstile}\ {\isacharparenleft}{\kern0pt}\isactrlbold {\isasymlambda}\isavar{c}{\isacharparenright}{\kern0pt}\ \isactrlbold {\isasymcdot}\ \isavar{x}{\isasymrbrakk}\ {\isasymLongrightarrow}\ \isavar{{\isasymDelta}}\ {\isasymturnstile}\ \isaconst{bsub}\ \isavar{x}\ \isavar{c}}%
}%
\SNIP{Hybrids-Paper-Statements:thm:gml-betaEq-0}{%
\isakeywordONE{thm}\isamarkupfalse%
\ gml{\isacharunderscore}{\kern0pt}betaEq%
\isanewline%
}%
\SNIP{Hybrids-Paper-Statements:thm:gml-betaEq-1}{%
\isa{{\isasymlbrakk}\isafree{W}\ \isavar{x}{\isacharsemicolon}{\kern0pt}\ \isavar{{\isasymDelta}}\ {\isasymturnstile}\ \isafree{sS}\ {\isacharparenleft}{\kern0pt}\isaconst{bsub}\ \isavar{x}\ \isavar{c}{\isacharparenright}{\kern0pt}{\isasymrbrakk}\ {\isasymLongrightarrow}\ \isavar{{\isasymDelta}}\ {\isasymturnstile}\ \isafree{sEq}\ {\isacharparenleft}{\kern0pt}{\isacharparenleft}{\kern0pt}\isactrlbold {\isasymlambda}\isavar{c}{\isacharparenright}{\kern0pt}\ \isactrlbold {\isasymcdot}\ \isavar{x}{\isacharparenright}{\kern0pt}\ {\isacharparenleft}{\kern0pt}\isaconst{bsub}\ \isavar{x}\ \isavar{c}{\isacharparenright}{\kern0pt}}%
}%
\SNIP{Hybrids-Paper-Statements:thm:gml-betaI-0}{%
\isakeywordONE{thm}\isamarkupfalse%
\ gml{\isacharunderscore}{\kern0pt}betaI%
\isanewline%
}%
\SNIP{Hybrids-Paper-Statements:thm:gml-betaI-1}{%
\isa{{\isasymlbrakk}\isafree{W}\ \isavar{x}{\isacharsemicolon}{\kern0pt}\ \isavar{{\isasymDelta}}\ {\isasymturnstile}\ \isaconst{bsub}\ \isavar{x}\ \isavar{c}{\isasymrbrakk}\ {\isasymLongrightarrow}\ \isavar{{\isasymDelta}}\ {\isasymturnstile}\ {\isacharparenleft}{\kern0pt}\isactrlbold {\isasymlambda}\isavar{c}{\isacharparenright}{\kern0pt}\ \isactrlbold {\isasymcdot}\ \isavar{x}}%
}%
\SNIP{Hybrids-Paper-Statements:thm:gml-beta-eq-0}{%
\isakeywordONE{thm}\isamarkupfalse%
\ gml{\isacharunderscore}{\kern0pt}beta{\isacharunderscore}{\kern0pt}eq%
\isanewline%
}%
\SNIP{Hybrids-Paper-Statements:thm:gml-beta-eq-1}{%
\isa{{\isasymlbrakk}\isaconst{wfcW}\ \isafree{W}\ \isavar{{\isasymDelta}}{\isacharsemicolon}{\kern0pt}\ \isavar{{\isasymDelta}}\ {\isasymturnstile}\ \isafree{sS}\ \isavar{a}{\isacharsemicolon}{\kern0pt}\ \isafree{W}\ \isavar{b}{\isacharsemicolon}{\kern0pt}\ \isafree{W}\ \isavar{t}{\isacharsemicolon}{\kern0pt}\ {\isasymAnd}\isabound{{\isasymDelta}{\isacharprime}{\kern0pt}}\ \isabound{x}{\isachardot}{\kern0pt}\ {\isasymlbrakk}\isaconst{wfcW}\ \isafree{W}\ \isabound{{\isasymDelta}{\isacharprime}{\kern0pt}}{\isacharsemicolon}{\kern0pt}\ {\isasymAnd}\isabound{{\isasymphi}}{\isachardot}{\kern0pt}\ \isavar{{\isasymDelta}}\ {\isasymturnstile}\ \isabound{{\isasymphi}}\ {\isasymLongrightarrow}\ \isabound{{\isasymDelta}{\isacharprime}{\kern0pt}}\ {\isasymturnstile}\ \isabound{{\isasymphi}}{\isacharsemicolon}{\kern0pt}\ \isabound{{\isasymDelta}{\isacharprime}{\kern0pt}}\ {\isasymturnstile}\ \isafree{sS}\ \isabound{x}{\isacharsemicolon}{\kern0pt}\ \isabound{{\isasymDelta}{\isacharprime}{\kern0pt}}\ {\isasymturnstile}\ \isafree{sMem}\ \isabound{x}\ \isavar{a}{\isasymrbrakk}\ {\isasymLongrightarrow}\ \isabound{{\isasymDelta}{\isacharprime}{\kern0pt}}\ {\isasymturnstile}\ \isafree{sS}\ {\isacharparenleft}{\kern0pt}\isaconst{bsub}\ \isabound{x}\ \isavar{b}{\isacharparenright}{\kern0pt}{\isacharsemicolon}{\kern0pt}\ {\isasymAnd}\isabound{{\isasymDelta}{\isacharprime}{\kern0pt}}\ \isabound{x}{\isachardot}{\kern0pt}\ {\isasymlbrakk}\isaconst{wfcW}\ \isafree{W}\ \isabound{{\isasymDelta}{\isacharprime}{\kern0pt}}{\isacharsemicolon}{\kern0pt}\ {\isasymAnd}\isabound{{\isasymphi}}{\isachardot}{\kern0pt}\ \isavar{{\isasymDelta}}\ {\isasymturnstile}\ \isabound{{\isasymphi}}\ {\isasymLongrightarrow}\ \isabound{{\isasymDelta}{\isacharprime}{\kern0pt}}\ {\isasymturnstile}\ \isabound{{\isasymphi}}{\isacharsemicolon}{\kern0pt}\ \isabound{{\isasymDelta}{\isacharprime}{\kern0pt}}\ {\isasymturnstile}\ \isafree{sS}\ \isabound{x}{\isacharsemicolon}{\kern0pt}\ \isabound{{\isasymDelta}{\isacharprime}{\kern0pt}}\ {\isasymturnstile}\ \isafree{sMem}\ \isabound{x}\ \isavar{a}{\isasymrbrakk}\ {\isasymLongrightarrow}\ \isabound{{\isasymDelta}{\isacharprime}{\kern0pt}}\ {\isasymturnstile}\ \isafree{sMem}\ {\isacharparenleft}{\kern0pt}\isaconst{bsub}\ \isabound{x}\ \isavar{t}{\isacharparenright}{\kern0pt}\ {\isacharparenleft}{\kern0pt}\isaconst{bsub}\ \isabound{x}\ \isavar{b}{\isacharparenright}{\kern0pt}{\isacharsemicolon}{\kern0pt}\ \isavar{{\isasymDelta}}\ {\isasymturnstile}\ \isafree{sS}\ \isavar{x}{\isacharsemicolon}{\kern0pt}\ \isavar{{\isasymDelta}}\ {\isasymturnstile}\ \isafree{sMem}\ \isavar{x}\ \isavar{a}{\isasymrbrakk}\ {\isasymLongrightarrow}\ \isavar{{\isasymDelta}}\ {\isasymturnstile}\ \isafree{sEq}\ {\isacharparenleft}{\kern0pt}\isaconst{gml{\isacharunderscore}{\kern0pt}app}\ {\isacharparenleft}{\kern0pt}\isaconst{gml{\isacharunderscore}{\kern0pt}lam}\ \isavar{a}\ \isavar{t}{\isacharparenright}{\kern0pt}\ \isavar{x}{\isacharparenright}{\kern0pt}\ {\isacharparenleft}{\kern0pt}\isaconst{bsub}\ \isavar{x}\ \isavar{t}{\isacharparenright}{\kern0pt}}%
}%
\SNIP{Hybrids-Paper-Statements:thm:gml-bexB-0}{%
\isakeywordONE{thm}\isamarkupfalse%
\ gml{\isacharunderscore}{\kern0pt}bexB%
\isanewline%
}%
\SNIP{Hybrids-Paper-Statements:thm:gml-bexB-1}{%
\isa{{\isasymlbrakk}\isaconst{wfcW}\ \isafree{W}\ \isavar{{\isasymDelta}}{\isacharsemicolon}{\kern0pt}\ \isavar{{\isasymDelta}}\ {\isasymturnstile}\ \isafree{sS}\ \isavar{a}{\isacharsemicolon}{\kern0pt}\ \isafree{W}\ \isavar{c}{\isacharsemicolon}{\kern0pt}\ {\isasymAnd}\isabound{{\isasymDelta}{\isacharprime}{\kern0pt}}\ \isabound{x}{\isachardot}{\kern0pt}\ {\isasymlbrakk}\isaconst{wfcW}\ \isafree{W}\ \isabound{{\isasymDelta}{\isacharprime}{\kern0pt}}{\isacharsemicolon}{\kern0pt}\ {\isasymAnd}\isabound{{\isasymphi}}{\isachardot}{\kern0pt}\ \isavar{{\isasymDelta}}\ {\isasymturnstile}\ \isabound{{\isasymphi}}\ {\isasymLongrightarrow}\ \isabound{{\isasymDelta}{\isacharprime}{\kern0pt}}\ {\isasymturnstile}\ \isabound{{\isasymphi}}{\isacharsemicolon}{\kern0pt}\ \isabound{{\isasymDelta}{\isacharprime}{\kern0pt}}\ {\isasymturnstile}\ \isafree{sS}\ \isabound{x}{\isacharsemicolon}{\kern0pt}\ \isabound{{\isasymDelta}{\isacharprime}{\kern0pt}}\ {\isasymturnstile}\ \isafree{sMem}\ \isabound{x}\ \isavar{a}{\isasymrbrakk}\ {\isasymLongrightarrow}\ \isabound{{\isasymDelta}{\isacharprime}{\kern0pt}}\ {\isasymturnstile}\ \isaconst{bsub}\ \isabound{x}\ \isavar{c}\ \isactrlbold B{\isasymrbrakk}\ {\isasymLongrightarrow}\ \isavar{{\isasymDelta}}\ {\isasymturnstile}\ \isaconst{sBex}\ \isavar{a}\ {\isacharparenleft}{\kern0pt}\isactrlbold {\isasymlambda}\isavar{c}{\isacharparenright}{\kern0pt}\ \isactrlbold B}%
}%
\SNIP{Hybrids-Paper-Statements:thm:gml-bexE-0}{%
\isakeywordONE{thm}\isamarkupfalse%
\ gml{\isacharunderscore}{\kern0pt}bexE%
\isanewline%
}%
\SNIP{Hybrids-Paper-Statements:thm:gml-bexE-1}{%
\isa{{\isasymlbrakk}\isaconst{wfcW}\ \isafree{W}\ \isavar{{\isasymDelta}}{\isacharsemicolon}{\kern0pt}\ \isavar{{\isasymDelta}}\ {\isasymturnstile}\ \isaconst{sBex}\ \isavar{a}\ {\isacharparenleft}{\kern0pt}\isactrlbold {\isasymlambda}\isavar{c}{\isacharparenright}{\kern0pt}{\isacharsemicolon}{\kern0pt}\ {\isasymAnd}\isabound{{\isasymDelta}{\isacharprime}{\kern0pt}}\ \isabound{x}{\isachardot}{\kern0pt}\ {\isasymlbrakk}\isaconst{wfcW}\ \isafree{W}\ \isabound{{\isasymDelta}{\isacharprime}{\kern0pt}}{\isacharsemicolon}{\kern0pt}\ {\isasymAnd}\isabound{{\isasymphi}}{\isachardot}{\kern0pt}\ \isavar{{\isasymDelta}}\ {\isasymturnstile}\ \isabound{{\isasymphi}}\ {\isasymLongrightarrow}\ \isabound{{\isasymDelta}{\isacharprime}{\kern0pt}}\ {\isasymturnstile}\ \isabound{{\isasymphi}}{\isacharsemicolon}{\kern0pt}\ \isabound{{\isasymDelta}{\isacharprime}{\kern0pt}}\ {\isasymturnstile}\ \isafree{sS}\ \isabound{x}{\isacharsemicolon}{\kern0pt}\ \isabound{{\isasymDelta}{\isacharprime}{\kern0pt}}\ {\isasymturnstile}\ \isafree{sMem}\ \isabound{x}\ \isavar{a}{\isacharsemicolon}{\kern0pt}\ \isabound{{\isasymDelta}{\isacharprime}{\kern0pt}}\ {\isasymturnstile}\ \isaconst{bsub}\ \isabound{x}\ \isavar{c}{\isasymrbrakk}\ {\isasymLongrightarrow}\ \isabound{{\isasymDelta}{\isacharprime}{\kern0pt}}\ {\isasymturnstile}\ \isavar{G}{\isasymrbrakk}\ {\isasymLongrightarrow}\ \isavar{{\isasymDelta}}\ {\isasymturnstile}\ \isavar{G}}%
}%
\SNIP{Hybrids-Paper-Statements:thm:gml-c-kp-0}{%
\isakeywordONE{thm}\isamarkupfalse%
\ gml{\isacharunderscore}{\kern0pt}c{\isacharunderscore}{\kern0pt}kp%
\isanewline%
}%
\SNIP{Hybrids-Paper-Statements:thm:gml-c-kp-1}{%
\isa{{\isasymlbrakk}\isaconst{wfcW}\ \isafree{W}\ \isavar{{\isasymDelta}{\isacharprime}{\kern0pt}}{\isacharsemicolon}{\kern0pt}\ \isavar{{\isasymDelta}{\isacharprime}{\kern0pt}}\ {\isasymturnstile}\ \isafree{sS}\ \isavar{u}{\isacharsemicolon}{\kern0pt}\ \isavar{{\isasymDelta}{\isacharprime}{\kern0pt}}\ {\isasymturnstile}\ \isaconst{gml{\isacharunderscore}{\kern0pt}Univ}\ \isavar{u}{\isacharsemicolon}{\kern0pt}\ \isavar{{\isasymDelta}{\isacharprime}{\kern0pt}}\ {\isasymturnstile}\ \isafree{sMem}\ \isavar{x}\ \isavar{u}{\isacharsemicolon}{\kern0pt}\ \isavar{{\isasymDelta}{\isacharprime}{\kern0pt}}\ {\isasymturnstile}\ \isafree{sMem}\ \isavar{y}\ \isavar{u}{\isasymrbrakk}\ {\isasymLongrightarrow}\ \isavar{{\isasymDelta}{\isacharprime}{\kern0pt}}\ {\isasymturnstile}\ \isafree{sMem}\ {\isacharparenleft}{\kern0pt}\isaconst{gml{\isacharunderscore}{\kern0pt}kp}\ \isavar{x}\ \isavar{y}{\isacharparenright}{\kern0pt}\ \isavar{u}}%
}%
\SNIP{Hybrids-Paper-Statements:thm:gml-c-pair-0}{%
\isakeywordONE{thm}\isamarkupfalse%
\ gml{\isacharunderscore}{\kern0pt}c{\isacharunderscore}{\kern0pt}pair%
\isanewline%
}%
\SNIP{Hybrids-Paper-Statements:thm:gml-c-pair-1}{%
\isa{{\isasymlbrakk}\isaconst{wfcW}\ \isafree{W}\ \isavar{{\isasymDelta}{\isacharprime}{\kern0pt}}{\isacharsemicolon}{\kern0pt}\ \isavar{{\isasymDelta}{\isacharprime}{\kern0pt}}\ {\isasymturnstile}\ \isafree{sS}\ \isavar{u}{\isacharsemicolon}{\kern0pt}\ \isavar{{\isasymDelta}{\isacharprime}{\kern0pt}}\ {\isasymturnstile}\ \isaconst{gml{\isacharunderscore}{\kern0pt}Univ}\ \isavar{u}{\isacharsemicolon}{\kern0pt}\ \isavar{{\isasymDelta}{\isacharprime}{\kern0pt}}\ {\isasymturnstile}\ \isafree{sMem}\ \isavar{x}\ \isavar{u}{\isacharsemicolon}{\kern0pt}\ \isavar{{\isasymDelta}{\isacharprime}{\kern0pt}}\ {\isasymturnstile}\ \isafree{sMem}\ \isavar{y}\ \isavar{u}{\isasymrbrakk}\ {\isasymLongrightarrow}\ \isavar{{\isasymDelta}{\isacharprime}{\kern0pt}}\ {\isasymturnstile}\ \isafree{sMem}\ {\isacharparenleft}{\kern0pt}\isafree{sPair}\ \isavar{x}\ \isavar{y}{\isacharparenright}{\kern0pt}\ \isavar{u}}%
}%
\SNIP{Hybrids-Paper-Statements:thm:gml-c-pow-0}{%
\isakeywordONE{thm}\isamarkupfalse%
\ gml{\isacharunderscore}{\kern0pt}c{\isacharunderscore}{\kern0pt}pow%
\isanewline%
}%
\SNIP{Hybrids-Paper-Statements:thm:gml-c-pow-1}{%
\isa{{\isasymlbrakk}\isaconst{wfcW}\ \isafree{W}\ \isavar{{\isasymDelta}{\isacharprime}{\kern0pt}}{\isacharsemicolon}{\kern0pt}\ \isavar{{\isasymDelta}{\isacharprime}{\kern0pt}}\ {\isasymturnstile}\ \isafree{sS}\ \isavar{u}{\isacharsemicolon}{\kern0pt}\ \isavar{{\isasymDelta}{\isacharprime}{\kern0pt}}\ {\isasymturnstile}\ \isaconst{gml{\isacharunderscore}{\kern0pt}Univ}\ \isavar{u}{\isacharsemicolon}{\kern0pt}\ \isavar{{\isasymDelta}{\isacharprime}{\kern0pt}}\ {\isasymturnstile}\ \isafree{sMem}\ \isavar{x}\ \isavar{u}{\isasymrbrakk}\ {\isasymLongrightarrow}\ \isavar{{\isasymDelta}{\isacharprime}{\kern0pt}}\ {\isasymturnstile}\ \isafree{sMem}\ {\isacharparenleft}{\kern0pt}\isafree{sPow}\ \isavar{x}{\isacharparenright}{\kern0pt}\ \isavar{u}}%
}%
\SNIP{Hybrids-Paper-Statements:thm:gml-c-tr-0}{%
\isakeywordONE{thm}\isamarkupfalse%
\ gml{\isacharunderscore}{\kern0pt}c{\isacharunderscore}{\kern0pt}tr%
\isanewline%
}%
\SNIP{Hybrids-Paper-Statements:thm:gml-c-tr-1}{%
\isa{{\isasymlbrakk}\isavar{{\isasymDelta}{\isacharprime}{\kern0pt}}\ {\isasymturnstile}\ \isafree{sS}\ \isavar{u}{\isacharsemicolon}{\kern0pt}\ \isavar{{\isasymDelta}{\isacharprime}{\kern0pt}}\ {\isasymturnstile}\ \isaconst{gml{\isacharunderscore}{\kern0pt}Univ}\ \isavar{u}{\isacharsemicolon}{\kern0pt}\ \isavar{{\isasymDelta}{\isacharprime}{\kern0pt}}\ {\isasymturnstile}\ \isafree{sMem}\ \isavar{y}\ \isavar{u}{\isacharsemicolon}{\kern0pt}\ \isavar{{\isasymDelta}{\isacharprime}{\kern0pt}}\ {\isasymturnstile}\ \isafree{sMem}\ \isavar{z}\ \isavar{y}{\isasymrbrakk}\ {\isasymLongrightarrow}\ \isavar{{\isasymDelta}{\isacharprime}{\kern0pt}}\ {\isasymturnstile}\ \isafree{sMem}\ \isavar{z}\ \isavar{u}}%
}%
\SNIP{Hybrids-Paper-Statements:thm:gml-c-uni-0}{%
\isakeywordONE{thm}\isamarkupfalse%
\ gml{\isacharunderscore}{\kern0pt}c{\isacharunderscore}{\kern0pt}uni%
\isanewline%
}%
\SNIP{Hybrids-Paper-Statements:thm:gml-c-uni-1}{%
\isa{{\isasymlbrakk}\isaconst{wfcW}\ \isafree{W}\ \isavar{{\isasymDelta}{\isacharprime}{\kern0pt}}{\isacharsemicolon}{\kern0pt}\ \isavar{{\isasymDelta}{\isacharprime}{\kern0pt}}\ {\isasymturnstile}\ \isafree{sS}\ \isavar{u}{\isacharsemicolon}{\kern0pt}\ \isavar{{\isasymDelta}{\isacharprime}{\kern0pt}}\ {\isasymturnstile}\ \isaconst{gml{\isacharunderscore}{\kern0pt}Univ}\ \isavar{u}{\isacharsemicolon}{\kern0pt}\ \isavar{{\isasymDelta}{\isacharprime}{\kern0pt}}\ {\isasymturnstile}\ \isafree{sMem}\ \isavar{x}\ \isavar{u}{\isasymrbrakk}\ {\isasymLongrightarrow}\ \isavar{{\isasymDelta}{\isacharprime}{\kern0pt}}\ {\isasymturnstile}\ \isafree{sMem}\ {\isacharparenleft}{\kern0pt}\isafree{sUni}\ \isavar{x}{\isacharparenright}{\kern0pt}\ \isavar{u}}%
}%
\SNIP{Hybrids-Paper-Statements:thm:gml-c-vn-0}{%
\isakeywordONE{thm}\isamarkupfalse%
\ gml{\isacharunderscore}{\kern0pt}c{\isacharunderscore}{\kern0pt}vn%
\isanewline%
}%
\SNIP{Hybrids-Paper-Statements:thm:gml-c-vn-1}{%
\isa{{\isasymlbrakk}\isaconst{wfcW}\ \isafree{W}\ \isavar{{\isasymDelta}}{\isacharsemicolon}{\kern0pt}\ \isavar{{\isasymDelta}}\ {\isasymturnstile}\ \isafree{sS}\ \isavar{u}{\isacharsemicolon}{\kern0pt}\ \isavar{{\isasymDelta}}\ {\isasymturnstile}\ \isaconst{gml{\isacharunderscore}{\kern0pt}UnivF}\ \isavar{u}{\isasymrbrakk}\ {\isasymLongrightarrow}\ \isavar{{\isasymDelta}}\ {\isasymturnstile}\ \isafree{sMem}\ {\isacharparenleft}{\kern0pt}\isaconst{gml{\isacharunderscore}{\kern0pt}vn}\ \isavar{k}{\isacharparenright}{\kern0pt}\ \isavar{u}}%
}%
\SNIP{Hybrids-Paper-Statements:thm:gml-emp-absurd-0}{%
\isakeywordONE{thm}\isamarkupfalse%
\ gml{\isacharunderscore}{\kern0pt}emp{\isacharunderscore}{\kern0pt}absurd%
\isanewline%
}%
\SNIP{Hybrids-Paper-Statements:thm:gml-emp-absurd-1}{%
\isa{{\isasymlbrakk}\isavar{{\isasymDelta}}\ {\isasymturnstile}\ \isafree{sMem}\ \isavar{x}\ \isafree{sEmp}{\isacharsemicolon}{\kern0pt}\ \isavar{{\isasymDelta}}\ {\isasymturnstile}\ \isafree{sS}\ \isavar{x}{\isacharsemicolon}{\kern0pt}\ \isafree{W}\ \isavar{G}{\isasymrbrakk}\ {\isasymLongrightarrow}\ \isavar{{\isasymDelta}}\ {\isasymturnstile}\ \isavar{G}}%
}%
\SNIP{Hybrids-Paper-Statements:thm:gml-eta-0}{%
\isakeywordONE{thm}\isamarkupfalse%
\ gml{\isacharunderscore}{\kern0pt}eta%
\isanewline%
}%
\SNIP{Hybrids-Paper-Statements:thm:gml-eta-1}{%
\isa{{\isasymlbrakk}\isaconst{wfcW}\ \isafree{W}\ \isavar{{\isasymDelta}}{\isacharsemicolon}{\kern0pt}\ \isavar{{\isasymDelta}}\ {\isasymturnstile}\ \isafree{sS}\ \isavar{a}{\isacharsemicolon}{\kern0pt}\ \isafree{W}\ \isavar{b}{\isacharsemicolon}{\kern0pt}\ {\isasymAnd}\isabound{{\isasymDelta}{\isacharprime}{\kern0pt}}\ \isabound{x}{\isachardot}{\kern0pt}\ {\isasymlbrakk}\isaconst{wfcW}\ \isafree{W}\ \isabound{{\isasymDelta}{\isacharprime}{\kern0pt}}{\isacharsemicolon}{\kern0pt}\ {\isasymAnd}\isabound{{\isasymphi}}{\isachardot}{\kern0pt}\ \isavar{{\isasymDelta}}\ {\isasymturnstile}\ \isabound{{\isasymphi}}\ {\isasymLongrightarrow}\ \isabound{{\isasymDelta}{\isacharprime}{\kern0pt}}\ {\isasymturnstile}\ \isabound{{\isasymphi}}{\isacharsemicolon}{\kern0pt}\ \isabound{{\isasymDelta}{\isacharprime}{\kern0pt}}\ {\isasymturnstile}\ \isafree{sS}\ \isabound{x}{\isacharsemicolon}{\kern0pt}\ \isabound{{\isasymDelta}{\isacharprime}{\kern0pt}}\ {\isasymturnstile}\ \isafree{sMem}\ \isabound{x}\ \isavar{a}{\isasymrbrakk}\ {\isasymLongrightarrow}\ \isabound{{\isasymDelta}{\isacharprime}{\kern0pt}}\ {\isasymturnstile}\ \isafree{sS}\ {\isacharparenleft}{\kern0pt}\isaconst{bsub}\ \isabound{x}\ \isavar{b}{\isacharparenright}{\kern0pt}{\isacharsemicolon}{\kern0pt}\ \isavar{{\isasymDelta}}\ {\isasymturnstile}\ \isafree{sMem}\ \isavar{f}\ {\isacharparenleft}{\kern0pt}\isaconst{gml{\isacharunderscore}{\kern0pt}pi}\ \isavar{a}\ \isavar{b}{\isacharparenright}{\kern0pt}{\isasymrbrakk}\ {\isasymLongrightarrow}\ \isavar{{\isasymDelta}}\ {\isasymturnstile}\ \isafree{sEq}\ {\isacharparenleft}{\kern0pt}\isaconst{gml{\isacharunderscore}{\kern0pt}lam}\ \isavar{a}\ {\isacharparenleft}{\kern0pt}\isaconst{gml{\isacharunderscore}{\kern0pt}app}\ {\isacharparenleft}{\kern0pt}\isaconst{lift}\ {\isadigit{0}}\ {\isacharparenleft}{\kern0pt}\isaconst{Suc}\ {\isadigit{0}}{\isacharparenright}{\kern0pt}\ \isavar{f}{\isacharparenright}{\kern0pt}\ \isactrlbold v\isactrlsub {\isadigit{0}}{\isacharparenright}{\kern0pt}{\isacharparenright}{\kern0pt}\ \isavar{f}}%
}%
\SNIP{Hybrids-Paper-Statements:thm:gml-exE-0}{%
\isakeywordONE{thm}\isamarkupfalse%
\ gml{\isacharunderscore}{\kern0pt}exE%
\isanewline%
}%
\SNIP{Hybrids-Paper-Statements:thm:gml-exE-1}{%
\isa{{\isasymlbrakk}\isaconst{wfcW}\ \isafree{W}\ \isavar{{\isasymDelta}}{\isacharsemicolon}{\kern0pt}\ \isavar{{\isasymDelta}}\ {\isasymturnstile}\ \isactrlbold {\isasymnot}\isafree{sAll}\ {\isacharparenleft}{\kern0pt}\isactrlbold {\isasymlambda}{\isacharparenleft}{\kern0pt}\isactrlbold {\isasymnot}\isavar{c}{\isacharparenright}{\kern0pt}{\isacharparenright}{\kern0pt}{\isacharsemicolon}{\kern0pt}\ {\isasymAnd}\isabound{{\isasymDelta}{\isacharprime}{\kern0pt}}\ \isabound{v}{\isachardot}{\kern0pt}\ {\isasymlbrakk}\isaconst{wfcW}\ \isafree{W}\ \isabound{{\isasymDelta}{\isacharprime}{\kern0pt}}{\isacharsemicolon}{\kern0pt}\ {\isasymAnd}\isabound{{\isasymphi}}{\isachardot}{\kern0pt}\ \isavar{{\isasymDelta}}\ {\isasymturnstile}\ \isabound{{\isasymphi}}\ {\isasymLongrightarrow}\ \isabound{{\isasymDelta}{\isacharprime}{\kern0pt}}\ {\isasymturnstile}\ \isabound{{\isasymphi}}{\isacharsemicolon}{\kern0pt}\ \isabound{{\isasymDelta}{\isacharprime}{\kern0pt}}\ {\isasymturnstile}\ \isafree{sS}\ \isabound{v}{\isacharsemicolon}{\kern0pt}\ \isabound{{\isasymDelta}{\isacharprime}{\kern0pt}}\ {\isasymturnstile}\ \isaconst{bsub}\ \isabound{v}\ \isavar{c}{\isasymrbrakk}\ {\isasymLongrightarrow}\ \isabound{{\isasymDelta}{\isacharprime}{\kern0pt}}\ {\isasymturnstile}\ \isavar{G}{\isasymrbrakk}\ {\isasymLongrightarrow}\ \isavar{{\isasymDelta}}\ {\isasymturnstile}\ \isavar{G}}%
}%
\SNIP{Hybrids-Paper-Statements:thm:gml-exI-0}{%
\isakeywordONE{thm}\isamarkupfalse%
\ gml{\isacharunderscore}{\kern0pt}exI%
\isanewline%
}%
\SNIP{Hybrids-Paper-Statements:thm:gml-exI-1}{%
\isa{{\isasymlbrakk}\isavar{{\isasymDelta}}\ {\isasymturnstile}\ \isaconst{bsub}\ \isavar{v}\ \isavar{c}{\isacharsemicolon}{\kern0pt}\ \isavar{{\isasymDelta}}\ {\isasymturnstile}\ \isafree{sS}\ \isavar{v}{\isasymrbrakk}\ {\isasymLongrightarrow}\ \isavar{{\isasymDelta}}\ {\isasymturnstile}\ \isactrlbold {\isasymnot}\isafree{sAll}\ {\isacharparenleft}{\kern0pt}\isactrlbold {\isasymlambda}{\isacharparenleft}{\kern0pt}\isactrlbold {\isasymnot}\isavar{c}{\isacharparenright}{\kern0pt}{\isacharparenright}{\kern0pt}}%
}%
\SNIP{Hybrids-Paper-Statements:thm:gml-fn-B-0}{%
\isakeywordONE{thm}\isamarkupfalse%
\ gml{\isacharunderscore}{\kern0pt}fn{\isacharunderscore}{\kern0pt}B%
\isanewline%
}%
\SNIP{Hybrids-Paper-Statements:thm:gml-fn-B-1}{%
\isa{{\isasymlbrakk}\isaconst{wfcW}\ \isafree{W}\ \isavar{{\isasymDelta}}{\isacharsemicolon}{\kern0pt}\ \isavar{{\isasymDelta}}\ {\isasymturnstile}\ \isafree{sS}\ \isavar{a}{\isacharsemicolon}{\kern0pt}\ \isavar{{\isasymDelta}}\ {\isasymturnstile}\ \isafree{sS}\ \isavar{f}{\isasymrbrakk}\ {\isasymLongrightarrow}\ \isavar{{\isasymDelta}}\ {\isasymturnstile}\ \isaconst{gml{\isacharunderscore}{\kern0pt}fn}\ \isavar{a}\ \isavar{f}\ \isactrlbold B}%
}%
\SNIP{Hybrids-Paper-Statements:thm:gml-funext-0}{%
\isakeywordONE{thm}\isamarkupfalse%
\ gml{\isacharunderscore}{\kern0pt}funext%
\isanewline%
}%
\SNIP{Hybrids-Paper-Statements:thm:gml-funext-1}{%
\isa{{\isasymlbrakk}\isaconst{wfcW}\ \isafree{W}\ \isavar{{\isasymDelta}}{\isacharsemicolon}{\kern0pt}\ \isavar{{\isasymDelta}}\ {\isasymturnstile}\ \isafree{sS}\ \isavar{a}{\isacharsemicolon}{\kern0pt}\ \isafree{W}\ \isavar{b}{\isacharsemicolon}{\kern0pt}\ {\isasymAnd}\isabound{{\isasymDelta}{\isacharprime}{\kern0pt}}\ \isabound{x}{\isachardot}{\kern0pt}\ {\isasymlbrakk}\isaconst{wfcW}\ \isafree{W}\ \isabound{{\isasymDelta}{\isacharprime}{\kern0pt}}{\isacharsemicolon}{\kern0pt}\ {\isasymAnd}\isabound{{\isasymphi}}{\isachardot}{\kern0pt}\ \isavar{{\isasymDelta}}\ {\isasymturnstile}\ \isabound{{\isasymphi}}\ {\isasymLongrightarrow}\ \isabound{{\isasymDelta}{\isacharprime}{\kern0pt}}\ {\isasymturnstile}\ \isabound{{\isasymphi}}{\isacharsemicolon}{\kern0pt}\ \isabound{{\isasymDelta}{\isacharprime}{\kern0pt}}\ {\isasymturnstile}\ \isafree{sS}\ \isabound{x}{\isacharsemicolon}{\kern0pt}\ \isabound{{\isasymDelta}{\isacharprime}{\kern0pt}}\ {\isasymturnstile}\ \isafree{sMem}\ \isabound{x}\ \isavar{a}{\isasymrbrakk}\ {\isasymLongrightarrow}\ \isabound{{\isasymDelta}{\isacharprime}{\kern0pt}}\ {\isasymturnstile}\ \isafree{sS}\ {\isacharparenleft}{\kern0pt}\isaconst{bsub}\ \isabound{x}\ \isavar{b}{\isacharparenright}{\kern0pt}{\isacharsemicolon}{\kern0pt}\ \isavar{{\isasymDelta}}\ {\isasymturnstile}\ \isafree{sMem}\ \isavar{f}\ {\isacharparenleft}{\kern0pt}\isaconst{gml{\isacharunderscore}{\kern0pt}pi}\ \isavar{a}\ \isavar{b}{\isacharparenright}{\kern0pt}{\isacharsemicolon}{\kern0pt}\ \isavar{{\isasymDelta}}\ {\isasymturnstile}\ \isafree{sMem}\ \isavar{g}\ {\isacharparenleft}{\kern0pt}\isaconst{gml{\isacharunderscore}{\kern0pt}pi}\ \isavar{a}\ \isavar{b}{\isacharparenright}{\kern0pt}{\isacharsemicolon}{\kern0pt}\ {\isasymAnd}\isabound{{\isasymDelta}{\isacharprime}{\kern0pt}}\ \isabound{x}{\isachardot}{\kern0pt}\ {\isasymlbrakk}\isaconst{wfcW}\ \isafree{W}\ \isabound{{\isasymDelta}{\isacharprime}{\kern0pt}}{\isacharsemicolon}{\kern0pt}\ {\isasymAnd}\isabound{{\isasymphi}}{\isachardot}{\kern0pt}\ \isavar{{\isasymDelta}}\ {\isasymturnstile}\ \isabound{{\isasymphi}}\ {\isasymLongrightarrow}\ \isabound{{\isasymDelta}{\isacharprime}{\kern0pt}}\ {\isasymturnstile}\ \isabound{{\isasymphi}}{\isacharsemicolon}{\kern0pt}\ \isabound{{\isasymDelta}{\isacharprime}{\kern0pt}}\ {\isasymturnstile}\ \isafree{sS}\ \isabound{x}{\isacharsemicolon}{\kern0pt}\ \isabound{{\isasymDelta}{\isacharprime}{\kern0pt}}\ {\isasymturnstile}\ \isafree{sMem}\ \isabound{x}\ \isavar{a}{\isasymrbrakk}\ {\isasymLongrightarrow}\ \isabound{{\isasymDelta}{\isacharprime}{\kern0pt}}\ {\isasymturnstile}\ \isafree{sEq}\ {\isacharparenleft}{\kern0pt}\isaconst{gml{\isacharunderscore}{\kern0pt}app}\ \isavar{f}\ \isabound{x}{\isacharparenright}{\kern0pt}\ {\isacharparenleft}{\kern0pt}\isaconst{gml{\isacharunderscore}{\kern0pt}app}\ \isavar{g}\ \isabound{x}{\isacharparenright}{\kern0pt}{\isasymrbrakk}\ {\isasymLongrightarrow}\ \isavar{{\isasymDelta}}\ {\isasymturnstile}\ \isafree{sEq}\ \isavar{f}\ \isavar{g}}%
}%
\SNIP{Hybrids-Paper-Statements:thm:gml-funext-sub-0}{%
\isakeywordONE{thm}\isamarkupfalse%
\ gml{\isacharunderscore}{\kern0pt}funext{\isacharunderscore}{\kern0pt}sub%
\isanewline%
}%
\SNIP{Hybrids-Paper-Statements:thm:gml-funext-sub-1}{%
\isa{{\isasymlbrakk}\isaconst{wfcW}\ \isafree{W}\ \isavar{{\isasymDelta}}{\isacharsemicolon}{\kern0pt}\ \isavar{{\isasymDelta}}\ {\isasymturnstile}\ \isafree{sS}\ \isavar{a}{\isacharsemicolon}{\kern0pt}\ \isafree{W}\ \isavar{b}{\isacharsemicolon}{\kern0pt}\ {\isasymAnd}\isabound{{\isasymDelta}{\isacharprime}{\kern0pt}}\ \isabound{x}{\isachardot}{\kern0pt}\ {\isasymlbrakk}\isaconst{wfcW}\ \isafree{W}\ \isabound{{\isasymDelta}{\isacharprime}{\kern0pt}}{\isacharsemicolon}{\kern0pt}\ {\isasymAnd}\isabound{{\isasymphi}}{\isachardot}{\kern0pt}\ \isavar{{\isasymDelta}}\ {\isasymturnstile}\ \isabound{{\isasymphi}}\ {\isasymLongrightarrow}\ \isabound{{\isasymDelta}{\isacharprime}{\kern0pt}}\ {\isasymturnstile}\ \isabound{{\isasymphi}}{\isacharsemicolon}{\kern0pt}\ \isabound{{\isasymDelta}{\isacharprime}{\kern0pt}}\ {\isasymturnstile}\ \isafree{sS}\ \isabound{x}{\isacharsemicolon}{\kern0pt}\ \isabound{{\isasymDelta}{\isacharprime}{\kern0pt}}\ {\isasymturnstile}\ \isafree{sMem}\ \isabound{x}\ \isavar{a}{\isasymrbrakk}\ {\isasymLongrightarrow}\ \isabound{{\isasymDelta}{\isacharprime}{\kern0pt}}\ {\isasymturnstile}\ \isafree{sS}\ {\isacharparenleft}{\kern0pt}\isaconst{bsub}\ \isabound{x}\ \isavar{b}{\isacharparenright}{\kern0pt}{\isacharsemicolon}{\kern0pt}\ \isavar{{\isasymDelta}}\ {\isasymturnstile}\ \isafree{sMem}\ \isavar{f}\ {\isacharparenleft}{\kern0pt}\isaconst{gml{\isacharunderscore}{\kern0pt}pi}\ \isavar{a}\ \isavar{b}{\isacharparenright}{\kern0pt}{\isacharsemicolon}{\kern0pt}\ \isavar{{\isasymDelta}}\ {\isasymturnstile}\ \isafree{sMem}\ \isavar{g}\ {\isacharparenleft}{\kern0pt}\isaconst{gml{\isacharunderscore}{\kern0pt}pi}\ \isavar{a}\ \isavar{b}{\isacharparenright}{\kern0pt}{\isacharsemicolon}{\kern0pt}\ {\isasymAnd}\isabound{{\isasymDelta}{\isacharprime}{\kern0pt}}\ \isabound{x}{\isachardot}{\kern0pt}\ {\isasymlbrakk}\isaconst{wfcW}\ \isafree{W}\ \isabound{{\isasymDelta}{\isacharprime}{\kern0pt}}{\isacharsemicolon}{\kern0pt}\ {\isasymAnd}\isabound{{\isasymphi}}{\isachardot}{\kern0pt}\ \isavar{{\isasymDelta}}\ {\isasymturnstile}\ \isabound{{\isasymphi}}\ {\isasymLongrightarrow}\ \isabound{{\isasymDelta}{\isacharprime}{\kern0pt}}\ {\isasymturnstile}\ \isabound{{\isasymphi}}{\isacharsemicolon}{\kern0pt}\ \isabound{{\isasymDelta}{\isacharprime}{\kern0pt}}\ {\isasymturnstile}\ \isafree{sS}\ \isabound{x}{\isacharsemicolon}{\kern0pt}\ \isabound{{\isasymDelta}{\isacharprime}{\kern0pt}}\ {\isasymturnstile}\ \isafree{sMem}\ \isabound{x}\ \isavar{a}{\isasymrbrakk}\ {\isasymLongrightarrow}\ \isabound{{\isasymDelta}{\isacharprime}{\kern0pt}}\ {\isasymturnstile}\ \isafree{sEq}\ {\isacharparenleft}{\kern0pt}\isaconst{gml{\isacharunderscore}{\kern0pt}app}\ \isavar{f}\ \isabound{x}{\isacharparenright}{\kern0pt}\ {\isacharparenleft}{\kern0pt}\isaconst{gml{\isacharunderscore}{\kern0pt}app}\ \isavar{g}\ \isabound{x}{\isacharparenright}{\kern0pt}{\isacharsemicolon}{\kern0pt}\ \isaconst{wfcW}\ \isafree{W}\ \isavar{{\isasymDelta}{\isadigit{1}}{\isachardot}{\kern0pt}{\isadigit{0}}}{\isacharsemicolon}{\kern0pt}\ {\isasymAnd}\isabound{{\isasymphi}}{\isachardot}{\kern0pt}\ \isavar{{\isasymDelta}}\ {\isasymturnstile}\ \isabound{{\isasymphi}}\ {\isasymLongrightarrow}\ \isavar{{\isasymDelta}{\isadigit{1}}{\isachardot}{\kern0pt}{\isadigit{0}}}\ {\isasymturnstile}\ \isabound{{\isasymphi}}{\isacharsemicolon}{\kern0pt}\ \isavar{{\isasymDelta}{\isadigit{1}}{\isachardot}{\kern0pt}{\isadigit{0}}}\ {\isasymturnstile}\ \isafree{sMem}\ \isavar{w}\ \isavar{f}{\isasymrbrakk}\ {\isasymLongrightarrow}\ \isavar{{\isasymDelta}{\isadigit{1}}{\isachardot}{\kern0pt}{\isadigit{0}}}\ {\isasymturnstile}\ \isafree{sMem}\ \isavar{w}\ \isavar{g}}%
}%
\SNIP{Hybrids-Paper-Statements:thm:gml-id-refl-0}{%
\isakeywordONE{thm}\isamarkupfalse%
\ gml{\isacharunderscore}{\kern0pt}id{\isacharunderscore}{\kern0pt}refl%
\isanewline%
}%
\SNIP{Hybrids-Paper-Statements:thm:gml-id-refl-1}{%
\isa{{\isasymlbrakk}\isaconst{wfcW}\ \isafree{W}\ \isavar{{\isasymDelta}}{\isacharsemicolon}{\kern0pt}\ \isavar{{\isasymDelta}}\ {\isasymturnstile}\ \isafree{sS}\ \isavar{x}{\isacharsemicolon}{\kern0pt}\ \isavar{{\isasymDelta}}\ {\isasymturnstile}\ \isafree{sS}\ \isavar{y}{\isacharsemicolon}{\kern0pt}\ \isavar{{\isasymDelta}}\ {\isasymturnstile}\ \isafree{sMem}\ \isavar{c}\ {\isacharparenleft}{\kern0pt}\isaconst{gml{\isacharunderscore}{\kern0pt}idS}\ \isavar{x}\ \isavar{y}{\isacharparenright}{\kern0pt}{\isasymrbrakk}\ {\isasymLongrightarrow}\ \isavar{{\isasymDelta}}\ {\isasymturnstile}\ \isafree{sEq}\ \isavar{x}\ \isavar{y}}%
}%
\SNIP{Hybrids-Paper-Statements:thm:gml-id-uip-0}{%
\isakeywordONE{thm}\isamarkupfalse%
\ gml{\isacharunderscore}{\kern0pt}id{\isacharunderscore}{\kern0pt}uip%
\isanewline%
}%
\SNIP{Hybrids-Paper-Statements:thm:gml-id-uip-1}{%
\isa{{\isasymlbrakk}\isaconst{wfcW}\ \isafree{W}\ \isavar{{\isasymDelta}}{\isacharsemicolon}{\kern0pt}\ \isavar{{\isasymDelta}}\ {\isasymturnstile}\ \isafree{sS}\ \isavar{x}{\isacharsemicolon}{\kern0pt}\ \isavar{{\isasymDelta}}\ {\isasymturnstile}\ \isafree{sS}\ \isavar{y}{\isacharsemicolon}{\kern0pt}\ \isavar{{\isasymDelta}}\ {\isasymturnstile}\ \isafree{sMem}\ \isavar{c}\ {\isacharparenleft}{\kern0pt}\isaconst{gml{\isacharunderscore}{\kern0pt}idS}\ \isavar{x}\ \isavar{y}{\isacharparenright}{\kern0pt}{\isasymrbrakk}\ {\isasymLongrightarrow}\ \isavar{{\isasymDelta}}\ {\isasymturnstile}\ \isafree{sEq}\ \isavar{c}\ \isafree{sEmp}}%
}%
\SNIP{Hybrids-Paper-Statements:thm:gml-impI-0}{%
\isakeywordONE{thm}\isamarkupfalse%
\ gml{\isacharunderscore}{\kern0pt}impI%
\isanewline%
}%
\SNIP{Hybrids-Paper-Statements:thm:gml-impI-1}{%
\isa{{\isasymlbrakk}\isaconst{wfcW}\ \isafree{W}\ \isavar{{\isasymDelta}}{\isacharsemicolon}{\kern0pt}\ \isavar{{\isasymDelta}}\ {\isasymturnstile}\ \isavar{p}\ \isactrlbold B{\isacharsemicolon}{\kern0pt}\ {\isasymAnd}\isabound{{\isasymDelta}{\isacharprime}{\kern0pt}}{\isachardot}{\kern0pt}\ {\isasymlbrakk}\isaconst{wfcW}\ \isafree{W}\ \isabound{{\isasymDelta}{\isacharprime}{\kern0pt}}{\isacharsemicolon}{\kern0pt}\ {\isasymAnd}\isabound{{\isasymphi}}{\isachardot}{\kern0pt}\ \isavar{{\isasymDelta}}\ {\isasymturnstile}\ \isabound{{\isasymphi}}\ {\isasymLongrightarrow}\ \isabound{{\isasymDelta}{\isacharprime}{\kern0pt}}\ {\isasymturnstile}\ \isabound{{\isasymphi}}{\isacharsemicolon}{\kern0pt}\ \isabound{{\isasymDelta}{\isacharprime}{\kern0pt}}\ {\isasymturnstile}\ \isavar{p}{\isasymrbrakk}\ {\isasymLongrightarrow}\ \isabound{{\isasymDelta}{\isacharprime}{\kern0pt}}\ {\isasymturnstile}\ \isavar{q}{\isasymrbrakk}\ {\isasymLongrightarrow}\ \isavar{{\isasymDelta}}\ {\isasymturnstile}\ \isavar{p}\ \isactrlbold {\isasymlongrightarrow}\ \isavar{q}}%
}%
\SNIP{Hybrids-Paper-Statements:thm:gml-kp-S-0}{%
\isakeywordONE{thm}\isamarkupfalse%
\ gml{\isacharunderscore}{\kern0pt}kp{\isacharunderscore}{\kern0pt}S%
\isanewline%
}%
\SNIP{Hybrids-Paper-Statements:thm:gml-kp-S-1}{%
\isa{{\isasymlbrakk}\isavar{{\isasymDelta}}\ {\isasymturnstile}\ \isafree{sS}\ \isavar{x}{\isacharsemicolon}{\kern0pt}\ \isavar{{\isasymDelta}}\ {\isasymturnstile}\ \isafree{sS}\ \isavar{y}{\isasymrbrakk}\ {\isasymLongrightarrow}\ \isavar{{\isasymDelta}}\ {\isasymturnstile}\ \isafree{sS}\ {\isacharparenleft}{\kern0pt}\isaconst{gml{\isacharunderscore}{\kern0pt}kp}\ \isavar{x}\ \isavar{y}{\isacharparenright}{\kern0pt}}%
}%
\SNIP{Hybrids-Paper-Statements:thm:gml-kp-inj1-0}{%
\isakeywordONE{thm}\isamarkupfalse%
\ gml{\isacharunderscore}{\kern0pt}kp{\isacharunderscore}{\kern0pt}inj{\isadigit{1}}%
\isanewline%
}%
\SNIP{Hybrids-Paper-Statements:thm:gml-kp-inj1-1}{%
\isa{{\isasymlbrakk}\isaconst{wfcW}\ \isafree{W}\ \isavar{{\isasymDelta}}{\isacharsemicolon}{\kern0pt}\ \isavar{{\isasymDelta}}\ {\isasymturnstile}\ \isafree{sEq}\ {\isacharparenleft}{\kern0pt}\isaconst{gml{\isacharunderscore}{\kern0pt}kp}\ \isavar{a}\ \isavar{y}{\isacharparenright}{\kern0pt}\ {\isacharparenleft}{\kern0pt}\isaconst{gml{\isacharunderscore}{\kern0pt}kp}\ \isavar{x}\ \isavar{z}{\isacharparenright}{\kern0pt}{\isacharsemicolon}{\kern0pt}\ \isavar{{\isasymDelta}}\ {\isasymturnstile}\ \isafree{sS}\ \isavar{a}{\isacharsemicolon}{\kern0pt}\ \isavar{{\isasymDelta}}\ {\isasymturnstile}\ \isafree{sS}\ \isavar{y}{\isacharsemicolon}{\kern0pt}\ \isavar{{\isasymDelta}}\ {\isasymturnstile}\ \isafree{sS}\ \isavar{x}{\isacharsemicolon}{\kern0pt}\ \isavar{{\isasymDelta}}\ {\isasymturnstile}\ \isafree{sS}\ \isavar{z}{\isasymrbrakk}\ {\isasymLongrightarrow}\ \isavar{{\isasymDelta}}\ {\isasymturnstile}\ \isafree{sEq}\ \isavar{a}\ \isavar{x}}%
}%
\SNIP{Hybrids-Paper-Statements:thm:gml-kp-inj2-0}{%
\isakeywordONE{thm}\isamarkupfalse%
\ gml{\isacharunderscore}{\kern0pt}kp{\isacharunderscore}{\kern0pt}inj{\isadigit{2}}%
\isanewline%
}%
\SNIP{Hybrids-Paper-Statements:thm:gml-kp-inj2-1}{%
\isa{{\isasymlbrakk}\isaconst{wfcW}\ \isafree{W}\ \isavar{{\isasymDelta}}{\isacharsemicolon}{\kern0pt}\ \isavar{{\isasymDelta}}\ {\isasymturnstile}\ \isafree{sEq}\ {\isacharparenleft}{\kern0pt}\isaconst{gml{\isacharunderscore}{\kern0pt}kp}\ \isavar{a}\ \isavar{y}{\isacharparenright}{\kern0pt}\ {\isacharparenleft}{\kern0pt}\isaconst{gml{\isacharunderscore}{\kern0pt}kp}\ \isavar{x}\ \isavar{z}{\isacharparenright}{\kern0pt}{\isacharsemicolon}{\kern0pt}\ \isavar{{\isasymDelta}}\ {\isasymturnstile}\ \isafree{sS}\ \isavar{a}{\isacharsemicolon}{\kern0pt}\ \isavar{{\isasymDelta}}\ {\isasymturnstile}\ \isafree{sS}\ \isavar{y}{\isacharsemicolon}{\kern0pt}\ \isavar{{\isasymDelta}}\ {\isasymturnstile}\ \isafree{sS}\ \isavar{x}{\isacharsemicolon}{\kern0pt}\ \isavar{{\isasymDelta}}\ {\isasymturnstile}\ \isafree{sS}\ \isavar{z}{\isasymrbrakk}\ {\isasymLongrightarrow}\ \isavar{{\isasymDelta}}\ {\isasymturnstile}\ \isafree{sEq}\ \isavar{y}\ \isavar{z}}%
}%
\SNIP{Hybrids-Paper-Statements:thm:gml-kp-snd-or-0}{%
\isakeywordONE{thm}\isamarkupfalse%
\ gml{\isacharunderscore}{\kern0pt}kp{\isacharunderscore}{\kern0pt}snd{\isacharunderscore}{\kern0pt}or%
\isanewline%
}%
\SNIP{Hybrids-Paper-Statements:thm:gml-kp-snd-or-1}{%
\isa{{\isasymlbrakk}\isaconst{wfcW}\ \isafree{W}\ \isavar{{\isasymDelta}}{\isacharsemicolon}{\kern0pt}\ \isavar{{\isasymDelta}}\ {\isasymturnstile}\ \isafree{sEq}\ {\isacharparenleft}{\kern0pt}\isaconst{gml{\isacharunderscore}{\kern0pt}kp}\ \isavar{a}\ \isavar{y}{\isacharparenright}{\kern0pt}\ {\isacharparenleft}{\kern0pt}\isaconst{gml{\isacharunderscore}{\kern0pt}kp}\ \isavar{x}\ \isavar{z}{\isacharparenright}{\kern0pt}{\isacharsemicolon}{\kern0pt}\ \isavar{{\isasymDelta}}\ {\isasymturnstile}\ \isafree{sS}\ \isavar{a}{\isacharsemicolon}{\kern0pt}\ \isavar{{\isasymDelta}}\ {\isasymturnstile}\ \isafree{sS}\ \isavar{y}{\isacharsemicolon}{\kern0pt}\ \isavar{{\isasymDelta}}\ {\isasymturnstile}\ \isafree{sS}\ \isavar{x}{\isacharsemicolon}{\kern0pt}\ \isavar{{\isasymDelta}}\ {\isasymturnstile}\ \isafree{sS}\ \isavar{z}{\isasymrbrakk}\ {\isasymLongrightarrow}\ \isavar{{\isasymDelta}}\ {\isasymturnstile}\ \isafree{sEq}\ \isavar{y}\ \isavar{x}\ \isactrlbold {\isasymor}\ \isafree{sEq}\ \isavar{y}\ \isavar{z}}%
}%
\SNIP{Hybrids-Paper-Statements:thm:gml-lam-cong-0}{%
\isakeywordONE{thm}\isamarkupfalse%
\ gml{\isacharunderscore}{\kern0pt}lam{\isacharunderscore}{\kern0pt}cong%
\isanewline%
}%
\SNIP{Hybrids-Paper-Statements:thm:gml-lam-cong-1}{%
\isa{{\isasymlbrakk}\isaconst{wfcW}\ \isafree{W}\ \isavar{{\isasymDelta}}{\isacharsemicolon}{\kern0pt}\ \isavar{{\isasymDelta}}\ {\isasymturnstile}\ \isafree{sS}\ \isavar{a}{\isacharsemicolon}{\kern0pt}\ \isafree{W}\ \isavar{b}{\isacharsemicolon}{\kern0pt}\ \isafree{W}\ \isavar{t}{\isacharsemicolon}{\kern0pt}\ \isafree{W}\ \isavar{t{\isacharprime}{\kern0pt}}{\isacharsemicolon}{\kern0pt}\ {\isasymAnd}\isabound{{\isasymDelta}{\isacharprime}{\kern0pt}}\ \isabound{x}{\isachardot}{\kern0pt}\ {\isasymlbrakk}\isaconst{wfcW}\ \isafree{W}\ \isabound{{\isasymDelta}{\isacharprime}{\kern0pt}}{\isacharsemicolon}{\kern0pt}\ {\isasymAnd}\isabound{{\isasymphi}}{\isachardot}{\kern0pt}\ \isavar{{\isasymDelta}}\ {\isasymturnstile}\ \isabound{{\isasymphi}}\ {\isasymLongrightarrow}\ \isabound{{\isasymDelta}{\isacharprime}{\kern0pt}}\ {\isasymturnstile}\ \isabound{{\isasymphi}}{\isacharsemicolon}{\kern0pt}\ \isabound{{\isasymDelta}{\isacharprime}{\kern0pt}}\ {\isasymturnstile}\ \isafree{sS}\ \isabound{x}{\isacharsemicolon}{\kern0pt}\ \isabound{{\isasymDelta}{\isacharprime}{\kern0pt}}\ {\isasymturnstile}\ \isafree{sMem}\ \isabound{x}\ \isavar{a}{\isasymrbrakk}\ {\isasymLongrightarrow}\ \isabound{{\isasymDelta}{\isacharprime}{\kern0pt}}\ {\isasymturnstile}\ \isafree{sS}\ {\isacharparenleft}{\kern0pt}\isaconst{bsub}\ \isabound{x}\ \isavar{b}{\isacharparenright}{\kern0pt}{\isacharsemicolon}{\kern0pt}\ {\isasymAnd}\isabound{{\isasymDelta}{\isacharprime}{\kern0pt}}\ \isabound{x}{\isachardot}{\kern0pt}\ {\isasymlbrakk}\isaconst{wfcW}\ \isafree{W}\ \isabound{{\isasymDelta}{\isacharprime}{\kern0pt}}{\isacharsemicolon}{\kern0pt}\ {\isasymAnd}\isabound{{\isasymphi}}{\isachardot}{\kern0pt}\ \isavar{{\isasymDelta}}\ {\isasymturnstile}\ \isabound{{\isasymphi}}\ {\isasymLongrightarrow}\ \isabound{{\isasymDelta}{\isacharprime}{\kern0pt}}\ {\isasymturnstile}\ \isabound{{\isasymphi}}{\isacharsemicolon}{\kern0pt}\ \isabound{{\isasymDelta}{\isacharprime}{\kern0pt}}\ {\isasymturnstile}\ \isafree{sS}\ \isabound{x}{\isacharsemicolon}{\kern0pt}\ \isabound{{\isasymDelta}{\isacharprime}{\kern0pt}}\ {\isasymturnstile}\ \isafree{sMem}\ \isabound{x}\ \isavar{a}{\isasymrbrakk}\ {\isasymLongrightarrow}\ \isabound{{\isasymDelta}{\isacharprime}{\kern0pt}}\ {\isasymturnstile}\ \isafree{sMem}\ {\isacharparenleft}{\kern0pt}\isaconst{bsub}\ \isabound{x}\ \isavar{t}{\isacharparenright}{\kern0pt}\ {\isacharparenleft}{\kern0pt}\isaconst{bsub}\ \isabound{x}\ \isavar{b}{\isacharparenright}{\kern0pt}{\isacharsemicolon}{\kern0pt}\ {\isasymAnd}\isabound{{\isasymDelta}{\isacharprime}{\kern0pt}}\ \isabound{x}{\isachardot}{\kern0pt}\ {\isasymlbrakk}\isaconst{wfcW}\ \isafree{W}\ \isabound{{\isasymDelta}{\isacharprime}{\kern0pt}}{\isacharsemicolon}{\kern0pt}\ {\isasymAnd}\isabound{{\isasymphi}}{\isachardot}{\kern0pt}\ \isavar{{\isasymDelta}}\ {\isasymturnstile}\ \isabound{{\isasymphi}}\ {\isasymLongrightarrow}\ \isabound{{\isasymDelta}{\isacharprime}{\kern0pt}}\ {\isasymturnstile}\ \isabound{{\isasymphi}}{\isacharsemicolon}{\kern0pt}\ \isabound{{\isasymDelta}{\isacharprime}{\kern0pt}}\ {\isasymturnstile}\ \isafree{sS}\ \isabound{x}{\isacharsemicolon}{\kern0pt}\ \isabound{{\isasymDelta}{\isacharprime}{\kern0pt}}\ {\isasymturnstile}\ \isafree{sMem}\ \isabound{x}\ \isavar{a}{\isasymrbrakk}\ {\isasymLongrightarrow}\ \isabound{{\isasymDelta}{\isacharprime}{\kern0pt}}\ {\isasymturnstile}\ \isafree{sMem}\ {\isacharparenleft}{\kern0pt}\isaconst{bsub}\ \isabound{x}\ \isavar{t{\isacharprime}{\kern0pt}}{\isacharparenright}{\kern0pt}\ {\isacharparenleft}{\kern0pt}\isaconst{bsub}\ \isabound{x}\ \isavar{b}{\isacharparenright}{\kern0pt}{\isacharsemicolon}{\kern0pt}\ {\isasymAnd}\isabound{{\isasymDelta}{\isacharprime}{\kern0pt}}\ \isabound{x}{\isachardot}{\kern0pt}\ {\isasymlbrakk}\isaconst{wfcW}\ \isafree{W}\ \isabound{{\isasymDelta}{\isacharprime}{\kern0pt}}{\isacharsemicolon}{\kern0pt}\ {\isasymAnd}\isabound{{\isasymphi}}{\isachardot}{\kern0pt}\ \isavar{{\isasymDelta}}\ {\isasymturnstile}\ \isabound{{\isasymphi}}\ {\isasymLongrightarrow}\ \isabound{{\isasymDelta}{\isacharprime}{\kern0pt}}\ {\isasymturnstile}\ \isabound{{\isasymphi}}{\isacharsemicolon}{\kern0pt}\ \isabound{{\isasymDelta}{\isacharprime}{\kern0pt}}\ {\isasymturnstile}\ \isafree{sS}\ \isabound{x}{\isacharsemicolon}{\kern0pt}\ \isabound{{\isasymDelta}{\isacharprime}{\kern0pt}}\ {\isasymturnstile}\ \isafree{sMem}\ \isabound{x}\ \isavar{a}{\isasymrbrakk}\ {\isasymLongrightarrow}\ \isabound{{\isasymDelta}{\isacharprime}{\kern0pt}}\ {\isasymturnstile}\ \isafree{sEq}\ {\isacharparenleft}{\kern0pt}\isaconst{bsub}\ \isabound{x}\ \isavar{t}{\isacharparenright}{\kern0pt}\ {\isacharparenleft}{\kern0pt}\isaconst{bsub}\ \isabound{x}\ \isavar{t{\isacharprime}{\kern0pt}}{\isacharparenright}{\kern0pt}{\isasymrbrakk}\ {\isasymLongrightarrow}\ \isavar{{\isasymDelta}}\ {\isasymturnstile}\ \isafree{sEq}\ {\isacharparenleft}{\kern0pt}\isaconst{gml{\isacharunderscore}{\kern0pt}lam}\ \isavar{a}\ \isavar{t}{\isacharparenright}{\kern0pt}\ {\isacharparenleft}{\kern0pt}\isaconst{gml{\isacharunderscore}{\kern0pt}lam}\ \isavar{a}\ \isavar{t{\isacharprime}{\kern0pt}}{\isacharparenright}{\kern0pt}}%
}%
\SNIP{Hybrids-Paper-Statements:thm:gml-lam-facts-0}{%
\isakeywordONE{thm}\isamarkupfalse%
\ gml{\isacharunderscore}{\kern0pt}lam{\isacharunderscore}{\kern0pt}facts%
\isanewline%
}%
\SNIP{Hybrids-Paper-Statements:thm:gml-lam-facts-1}{%
\isa{{\isasymlbrakk}\isaconst{wfcW}\ \isafree{W}\ \isavar{{\isasymDelta}}{\isacharsemicolon}{\kern0pt}\ \isavar{{\isasymDelta}}\ {\isasymturnstile}\ \isafree{sS}\ \isavar{a}{\isacharsemicolon}{\kern0pt}\ \isafree{W}\ \isavar{b}{\isacharsemicolon}{\kern0pt}\ \isafree{W}\ \isavar{t}{\isacharsemicolon}{\kern0pt}\ {\isasymAnd}\isabound{{\isasymDelta}{\isacharprime}{\kern0pt}}\ \isabound{x}{\isachardot}{\kern0pt}\ {\isasymlbrakk}\isaconst{wfcW}\ \isafree{W}\ \isabound{{\isasymDelta}{\isacharprime}{\kern0pt}}{\isacharsemicolon}{\kern0pt}\ {\isasymAnd}\isabound{{\isasymphi}}{\isachardot}{\kern0pt}\ \isavar{{\isasymDelta}}\ {\isasymturnstile}\ \isabound{{\isasymphi}}\ {\isasymLongrightarrow}\ \isabound{{\isasymDelta}{\isacharprime}{\kern0pt}}\ {\isasymturnstile}\ \isabound{{\isasymphi}}{\isacharsemicolon}{\kern0pt}\ \isabound{{\isasymDelta}{\isacharprime}{\kern0pt}}\ {\isasymturnstile}\ \isafree{sS}\ \isabound{x}{\isacharsemicolon}{\kern0pt}\ \isabound{{\isasymDelta}{\isacharprime}{\kern0pt}}\ {\isasymturnstile}\ \isafree{sMem}\ \isabound{x}\ \isavar{a}{\isasymrbrakk}\ {\isasymLongrightarrow}\ \isabound{{\isasymDelta}{\isacharprime}{\kern0pt}}\ {\isasymturnstile}\ \isafree{sS}\ {\isacharparenleft}{\kern0pt}\isaconst{bsub}\ \isabound{x}\ \isavar{b}{\isacharparenright}{\kern0pt}{\isacharsemicolon}{\kern0pt}\ {\isasymAnd}\isabound{{\isasymDelta}{\isacharprime}{\kern0pt}}\ \isabound{x}{\isachardot}{\kern0pt}\ {\isasymlbrakk}\isaconst{wfcW}\ \isafree{W}\ \isabound{{\isasymDelta}{\isacharprime}{\kern0pt}}{\isacharsemicolon}{\kern0pt}\ {\isasymAnd}\isabound{{\isasymphi}}{\isachardot}{\kern0pt}\ \isavar{{\isasymDelta}}\ {\isasymturnstile}\ \isabound{{\isasymphi}}\ {\isasymLongrightarrow}\ \isabound{{\isasymDelta}{\isacharprime}{\kern0pt}}\ {\isasymturnstile}\ \isabound{{\isasymphi}}{\isacharsemicolon}{\kern0pt}\ \isabound{{\isasymDelta}{\isacharprime}{\kern0pt}}\ {\isasymturnstile}\ \isafree{sS}\ \isabound{x}{\isacharsemicolon}{\kern0pt}\ \isabound{{\isasymDelta}{\isacharprime}{\kern0pt}}\ {\isasymturnstile}\ \isafree{sMem}\ \isabound{x}\ \isavar{a}{\isasymrbrakk}\ {\isasymLongrightarrow}\ \isabound{{\isasymDelta}{\isacharprime}{\kern0pt}}\ {\isasymturnstile}\ \isafree{sMem}\ {\isacharparenleft}{\kern0pt}\isaconst{bsub}\ \isabound{x}\ \isavar{t}{\isacharparenright}{\kern0pt}\ {\isacharparenleft}{\kern0pt}\isaconst{bsub}\ \isabound{x}\ \isavar{b}{\isacharparenright}{\kern0pt}{\isasymrbrakk}\ {\isasymLongrightarrow}\ \isavar{{\isasymDelta}}\ {\isasymturnstile}\ \isafree{sS}\ {\isacharparenleft}{\kern0pt}\isaconst{gml{\isacharunderscore}{\kern0pt}lam}\ \isavar{a}\ \isavar{t}{\isacharparenright}{\kern0pt}\isasep\isanewline%
}%
\SNIP{Hybrids-Paper-Statements:thm:gml-lam-facts-2}{%
{\isasymlbrakk}\isaconst{wfcW}\ \isafree{W}\ \isavar{{\isasymDelta}}{\isacharsemicolon}{\kern0pt}\ \isavar{{\isasymDelta}}\ {\isasymturnstile}\ \isafree{sS}\ \isavar{a}{\isacharsemicolon}{\kern0pt}\ \isafree{W}\ \isavar{b}{\isacharsemicolon}{\kern0pt}\ \isafree{W}\ \isavar{t}{\isacharsemicolon}{\kern0pt}\ {\isasymAnd}\isabound{{\isasymDelta}{\isacharprime}{\kern0pt}}\ \isabound{x}{\isachardot}{\kern0pt}\ {\isasymlbrakk}\isaconst{wfcW}\ \isafree{W}\ \isabound{{\isasymDelta}{\isacharprime}{\kern0pt}}{\isacharsemicolon}{\kern0pt}\ {\isasymAnd}\isabound{{\isasymphi}}{\isachardot}{\kern0pt}\ \isavar{{\isasymDelta}}\ {\isasymturnstile}\ \isabound{{\isasymphi}}\ {\isasymLongrightarrow}\ \isabound{{\isasymDelta}{\isacharprime}{\kern0pt}}\ {\isasymturnstile}\ \isabound{{\isasymphi}}{\isacharsemicolon}{\kern0pt}\ \isabound{{\isasymDelta}{\isacharprime}{\kern0pt}}\ {\isasymturnstile}\ \isafree{sS}\ \isabound{x}{\isacharsemicolon}{\kern0pt}\ \isabound{{\isasymDelta}{\isacharprime}{\kern0pt}}\ {\isasymturnstile}\ \isafree{sMem}\ \isabound{x}\ \isavar{a}{\isasymrbrakk}\ {\isasymLongrightarrow}\ \isabound{{\isasymDelta}{\isacharprime}{\kern0pt}}\ {\isasymturnstile}\ \isafree{sS}\ {\isacharparenleft}{\kern0pt}\isaconst{bsub}\ \isabound{x}\ \isavar{b}{\isacharparenright}{\kern0pt}{\isacharsemicolon}{\kern0pt}\ {\isasymAnd}\isabound{{\isasymDelta}{\isacharprime}{\kern0pt}}\ \isabound{x}{\isachardot}{\kern0pt}\ {\isasymlbrakk}\isaconst{wfcW}\ \isafree{W}\ \isabound{{\isasymDelta}{\isacharprime}{\kern0pt}}{\isacharsemicolon}{\kern0pt}\ {\isasymAnd}\isabound{{\isasymphi}}{\isachardot}{\kern0pt}\ \isavar{{\isasymDelta}}\ {\isasymturnstile}\ \isabound{{\isasymphi}}\ {\isasymLongrightarrow}\ \isabound{{\isasymDelta}{\isacharprime}{\kern0pt}}\ {\isasymturnstile}\ \isabound{{\isasymphi}}{\isacharsemicolon}{\kern0pt}\ \isabound{{\isasymDelta}{\isacharprime}{\kern0pt}}\ {\isasymturnstile}\ \isafree{sS}\ \isabound{x}{\isacharsemicolon}{\kern0pt}\ \isabound{{\isasymDelta}{\isacharprime}{\kern0pt}}\ {\isasymturnstile}\ \isafree{sMem}\ \isabound{x}\ \isavar{a}{\isasymrbrakk}\ {\isasymLongrightarrow}\ \isabound{{\isasymDelta}{\isacharprime}{\kern0pt}}\ {\isasymturnstile}\ \isafree{sMem}\ {\isacharparenleft}{\kern0pt}\isaconst{bsub}\ \isabound{x}\ \isavar{t}{\isacharparenright}{\kern0pt}\ {\isacharparenleft}{\kern0pt}\isaconst{bsub}\ \isabound{x}\ \isavar{b}{\isacharparenright}{\kern0pt}{\isacharsemicolon}{\kern0pt}\ \isaconst{wfcW}\ \isafree{W}\ \isavar{{\isasymDelta}{\isacharprime}{\kern0pt}}{\isacharsemicolon}{\kern0pt}\ {\isasymAnd}\isabound{{\isasymphi}}{\isachardot}{\kern0pt}\ \isavar{{\isasymDelta}}\ {\isasymturnstile}\ \isabound{{\isasymphi}}\ {\isasymLongrightarrow}\ \isavar{{\isasymDelta}{\isacharprime}{\kern0pt}}\ {\isasymturnstile}\ \isabound{{\isasymphi}}{\isacharsemicolon}{\kern0pt}\ \isavar{{\isasymDelta}{\isacharprime}{\kern0pt}}\ {\isasymturnstile}\ \isafree{sS}\ \isavar{x}{\isacharsemicolon}{\kern0pt}\ \isavar{{\isasymDelta}{\isacharprime}{\kern0pt}}\ {\isasymturnstile}\ \isafree{sMem}\ \isavar{x}\ \isavar{a}{\isasymrbrakk}\ {\isasymLongrightarrow}\ \isavar{{\isasymDelta}{\isacharprime}{\kern0pt}}\ {\isasymturnstile}\ \isafree{sMem}\ {\isacharparenleft}{\kern0pt}\isaconst{gml{\isacharunderscore}{\kern0pt}kp}\ \isavar{x}\ {\isacharparenleft}{\kern0pt}\isaconst{bsub}\ \isavar{x}\ \isavar{t}{\isacharparenright}{\kern0pt}{\isacharparenright}{\kern0pt}\ {\isacharparenleft}{\kern0pt}\isaconst{gml{\isacharunderscore}{\kern0pt}lam}\ \isavar{a}\ \isavar{t}{\isacharparenright}{\kern0pt}\isasep\isanewline%
}%
\SNIP{Hybrids-Paper-Statements:thm:gml-lam-facts-3}{%
{\isasymlbrakk}\isaconst{wfcW}\ \isafree{W}\ \isavar{{\isasymDelta}}{\isacharsemicolon}{\kern0pt}\ \isavar{{\isasymDelta}}\ {\isasymturnstile}\ \isafree{sS}\ \isavar{a}{\isacharsemicolon}{\kern0pt}\ \isafree{W}\ \isavar{b}{\isacharsemicolon}{\kern0pt}\ \isafree{W}\ \isavar{t}{\isacharsemicolon}{\kern0pt}\ {\isasymAnd}\isabound{{\isasymDelta}{\isacharprime}{\kern0pt}}\ \isabound{x}{\isachardot}{\kern0pt}\ {\isasymlbrakk}\isaconst{wfcW}\ \isafree{W}\ \isabound{{\isasymDelta}{\isacharprime}{\kern0pt}}{\isacharsemicolon}{\kern0pt}\ {\isasymAnd}\isabound{{\isasymphi}}{\isachardot}{\kern0pt}\ \isavar{{\isasymDelta}}\ {\isasymturnstile}\ \isabound{{\isasymphi}}\ {\isasymLongrightarrow}\ \isabound{{\isasymDelta}{\isacharprime}{\kern0pt}}\ {\isasymturnstile}\ \isabound{{\isasymphi}}{\isacharsemicolon}{\kern0pt}\ \isabound{{\isasymDelta}{\isacharprime}{\kern0pt}}\ {\isasymturnstile}\ \isafree{sS}\ \isabound{x}{\isacharsemicolon}{\kern0pt}\ \isabound{{\isasymDelta}{\isacharprime}{\kern0pt}}\ {\isasymturnstile}\ \isafree{sMem}\ \isabound{x}\ \isavar{a}{\isasymrbrakk}\ {\isasymLongrightarrow}\ \isabound{{\isasymDelta}{\isacharprime}{\kern0pt}}\ {\isasymturnstile}\ \isafree{sS}\ {\isacharparenleft}{\kern0pt}\isaconst{bsub}\ \isabound{x}\ \isavar{b}{\isacharparenright}{\kern0pt}{\isacharsemicolon}{\kern0pt}\ {\isasymAnd}\isabound{{\isasymDelta}{\isacharprime}{\kern0pt}}\ \isabound{x}{\isachardot}{\kern0pt}\ {\isasymlbrakk}\isaconst{wfcW}\ \isafree{W}\ \isabound{{\isasymDelta}{\isacharprime}{\kern0pt}}{\isacharsemicolon}{\kern0pt}\ {\isasymAnd}\isabound{{\isasymphi}}{\isachardot}{\kern0pt}\ \isavar{{\isasymDelta}}\ {\isasymturnstile}\ \isabound{{\isasymphi}}\ {\isasymLongrightarrow}\ \isabound{{\isasymDelta}{\isacharprime}{\kern0pt}}\ {\isasymturnstile}\ \isabound{{\isasymphi}}{\isacharsemicolon}{\kern0pt}\ \isabound{{\isasymDelta}{\isacharprime}{\kern0pt}}\ {\isasymturnstile}\ \isafree{sS}\ \isabound{x}{\isacharsemicolon}{\kern0pt}\ \isabound{{\isasymDelta}{\isacharprime}{\kern0pt}}\ {\isasymturnstile}\ \isafree{sMem}\ \isabound{x}\ \isavar{a}{\isasymrbrakk}\ {\isasymLongrightarrow}\ \isabound{{\isasymDelta}{\isacharprime}{\kern0pt}}\ {\isasymturnstile}\ \isafree{sMem}\ {\isacharparenleft}{\kern0pt}\isaconst{bsub}\ \isabound{x}\ \isavar{t}{\isacharparenright}{\kern0pt}\ {\isacharparenleft}{\kern0pt}\isaconst{bsub}\ \isabound{x}\ \isavar{b}{\isacharparenright}{\kern0pt}{\isasymrbrakk}\ {\isasymLongrightarrow}\ \isavar{{\isasymDelta}}\ {\isasymturnstile}\ \isaconst{sSub}\ {\isacharparenleft}{\kern0pt}\isaconst{gml{\isacharunderscore}{\kern0pt}lam}\ \isavar{a}\ \isavar{t}{\isacharparenright}{\kern0pt}\ {\isacharparenleft}{\kern0pt}\isaconst{gml{\isacharunderscore}{\kern0pt}sig}\ \isavar{a}\ \isavar{b}{\isacharparenright}{\kern0pt}\isasep\isanewline%
}%
\SNIP{Hybrids-Paper-Statements:thm:gml-lam-facts-4}{%
{\isasymlbrakk}\isaconst{wfcW}\ \isafree{W}\ \isavar{{\isasymDelta}}{\isacharsemicolon}{\kern0pt}\ \isavar{{\isasymDelta}}\ {\isasymturnstile}\ \isafree{sS}\ \isavar{a}{\isacharsemicolon}{\kern0pt}\ \isafree{W}\ \isavar{b}{\isacharsemicolon}{\kern0pt}\ \isafree{W}\ \isavar{t}{\isacharsemicolon}{\kern0pt}\ {\isasymAnd}\isabound{{\isasymDelta}{\isacharprime}{\kern0pt}}\ \isabound{x}{\isachardot}{\kern0pt}\ {\isasymlbrakk}\isaconst{wfcW}\ \isafree{W}\ \isabound{{\isasymDelta}{\isacharprime}{\kern0pt}}{\isacharsemicolon}{\kern0pt}\ {\isasymAnd}\isabound{{\isasymphi}}{\isachardot}{\kern0pt}\ \isavar{{\isasymDelta}}\ {\isasymturnstile}\ \isabound{{\isasymphi}}\ {\isasymLongrightarrow}\ \isabound{{\isasymDelta}{\isacharprime}{\kern0pt}}\ {\isasymturnstile}\ \isabound{{\isasymphi}}{\isacharsemicolon}{\kern0pt}\ \isabound{{\isasymDelta}{\isacharprime}{\kern0pt}}\ {\isasymturnstile}\ \isafree{sS}\ \isabound{x}{\isacharsemicolon}{\kern0pt}\ \isabound{{\isasymDelta}{\isacharprime}{\kern0pt}}\ {\isasymturnstile}\ \isafree{sMem}\ \isabound{x}\ \isavar{a}{\isasymrbrakk}\ {\isasymLongrightarrow}\ \isabound{{\isasymDelta}{\isacharprime}{\kern0pt}}\ {\isasymturnstile}\ \isafree{sS}\ {\isacharparenleft}{\kern0pt}\isaconst{bsub}\ \isabound{x}\ \isavar{b}{\isacharparenright}{\kern0pt}{\isacharsemicolon}{\kern0pt}\ {\isasymAnd}\isabound{{\isasymDelta}{\isacharprime}{\kern0pt}}\ \isabound{x}{\isachardot}{\kern0pt}\ {\isasymlbrakk}\isaconst{wfcW}\ \isafree{W}\ \isabound{{\isasymDelta}{\isacharprime}{\kern0pt}}{\isacharsemicolon}{\kern0pt}\ {\isasymAnd}\isabound{{\isasymphi}}{\isachardot}{\kern0pt}\ \isavar{{\isasymDelta}}\ {\isasymturnstile}\ \isabound{{\isasymphi}}\ {\isasymLongrightarrow}\ \isabound{{\isasymDelta}{\isacharprime}{\kern0pt}}\ {\isasymturnstile}\ \isabound{{\isasymphi}}{\isacharsemicolon}{\kern0pt}\ \isabound{{\isasymDelta}{\isacharprime}{\kern0pt}}\ {\isasymturnstile}\ \isafree{sS}\ \isabound{x}{\isacharsemicolon}{\kern0pt}\ \isabound{{\isasymDelta}{\isacharprime}{\kern0pt}}\ {\isasymturnstile}\ \isafree{sMem}\ \isabound{x}\ \isavar{a}{\isasymrbrakk}\ {\isasymLongrightarrow}\ \isabound{{\isasymDelta}{\isacharprime}{\kern0pt}}\ {\isasymturnstile}\ \isafree{sMem}\ {\isacharparenleft}{\kern0pt}\isaconst{bsub}\ \isabound{x}\ \isavar{t}{\isacharparenright}{\kern0pt}\ {\isacharparenleft}{\kern0pt}\isaconst{bsub}\ \isabound{x}\ \isavar{b}{\isacharparenright}{\kern0pt}{\isasymrbrakk}\ {\isasymLongrightarrow}\ \isavar{{\isasymDelta}}\ {\isasymturnstile}\ \isaconst{gml{\isacharunderscore}{\kern0pt}tot}\ \isavar{a}\ {\isacharparenleft}{\kern0pt}\isaconst{gml{\isacharunderscore}{\kern0pt}lam}\ \isavar{a}\ \isavar{t}{\isacharparenright}{\kern0pt}\isasep\isanewline%
}%
\SNIP{Hybrids-Paper-Statements:thm:gml-lam-facts-5}{%
{\isasymlbrakk}\isaconst{wfcW}\ \isafree{W}\ \isavar{{\isasymDelta}}{\isacharsemicolon}{\kern0pt}\ \isavar{{\isasymDelta}}\ {\isasymturnstile}\ \isafree{sS}\ \isavar{a}{\isacharsemicolon}{\kern0pt}\ \isafree{W}\ \isavar{b}{\isacharsemicolon}{\kern0pt}\ \isafree{W}\ \isavar{t}{\isacharsemicolon}{\kern0pt}\ {\isasymAnd}\isabound{{\isasymDelta}{\isacharprime}{\kern0pt}}\ \isabound{x}{\isachardot}{\kern0pt}\ {\isasymlbrakk}\isaconst{wfcW}\ \isafree{W}\ \isabound{{\isasymDelta}{\isacharprime}{\kern0pt}}{\isacharsemicolon}{\kern0pt}\ {\isasymAnd}\isabound{{\isasymphi}}{\isachardot}{\kern0pt}\ \isavar{{\isasymDelta}}\ {\isasymturnstile}\ \isabound{{\isasymphi}}\ {\isasymLongrightarrow}\ \isabound{{\isasymDelta}{\isacharprime}{\kern0pt}}\ {\isasymturnstile}\ \isabound{{\isasymphi}}{\isacharsemicolon}{\kern0pt}\ \isabound{{\isasymDelta}{\isacharprime}{\kern0pt}}\ {\isasymturnstile}\ \isafree{sS}\ \isabound{x}{\isacharsemicolon}{\kern0pt}\ \isabound{{\isasymDelta}{\isacharprime}{\kern0pt}}\ {\isasymturnstile}\ \isafree{sMem}\ \isabound{x}\ \isavar{a}{\isasymrbrakk}\ {\isasymLongrightarrow}\ \isabound{{\isasymDelta}{\isacharprime}{\kern0pt}}\ {\isasymturnstile}\ \isafree{sS}\ {\isacharparenleft}{\kern0pt}\isaconst{bsub}\ \isabound{x}\ \isavar{b}{\isacharparenright}{\kern0pt}{\isacharsemicolon}{\kern0pt}\ {\isasymAnd}\isabound{{\isasymDelta}{\isacharprime}{\kern0pt}}\ \isabound{x}{\isachardot}{\kern0pt}\ {\isasymlbrakk}\isaconst{wfcW}\ \isafree{W}\ \isabound{{\isasymDelta}{\isacharprime}{\kern0pt}}{\isacharsemicolon}{\kern0pt}\ {\isasymAnd}\isabound{{\isasymphi}}{\isachardot}{\kern0pt}\ \isavar{{\isasymDelta}}\ {\isasymturnstile}\ \isabound{{\isasymphi}}\ {\isasymLongrightarrow}\ \isabound{{\isasymDelta}{\isacharprime}{\kern0pt}}\ {\isasymturnstile}\ \isabound{{\isasymphi}}{\isacharsemicolon}{\kern0pt}\ \isabound{{\isasymDelta}{\isacharprime}{\kern0pt}}\ {\isasymturnstile}\ \isafree{sS}\ \isabound{x}{\isacharsemicolon}{\kern0pt}\ \isabound{{\isasymDelta}{\isacharprime}{\kern0pt}}\ {\isasymturnstile}\ \isafree{sMem}\ \isabound{x}\ \isavar{a}{\isasymrbrakk}\ {\isasymLongrightarrow}\ \isabound{{\isasymDelta}{\isacharprime}{\kern0pt}}\ {\isasymturnstile}\ \isafree{sMem}\ {\isacharparenleft}{\kern0pt}\isaconst{bsub}\ \isabound{x}\ \isavar{t}{\isacharparenright}{\kern0pt}\ {\isacharparenleft}{\kern0pt}\isaconst{bsub}\ \isabound{x}\ \isavar{b}{\isacharparenright}{\kern0pt}{\isasymrbrakk}\ {\isasymLongrightarrow}\ \isavar{{\isasymDelta}}\ {\isasymturnstile}\ \isaconst{gml{\isacharunderscore}{\kern0pt}fun}\ \isavar{a}\ {\isacharparenleft}{\kern0pt}\isaconst{gml{\isacharunderscore}{\kern0pt}lam}\ \isavar{a}\ \isavar{t}{\isacharparenright}{\kern0pt}}%
}%
\SNIP{Hybrids-Paper-Statements:thm:gml-lam-mem-0}{%
\isakeywordONE{thm}\isamarkupfalse%
\ gml{\isacharunderscore}{\kern0pt}lam{\isacharunderscore}{\kern0pt}mem%
\isanewline%
}%
\SNIP{Hybrids-Paper-Statements:thm:gml-lam-mem-1}{%
\isa{{\isasymlbrakk}\isaconst{wfcW}\ \isafree{W}\ \isavar{{\isasymDelta}}{\isacharsemicolon}{\kern0pt}\ \isavar{{\isasymDelta}}\ {\isasymturnstile}\ \isafree{sS}\ \isavar{a}{\isacharsemicolon}{\kern0pt}\ \isafree{W}\ \isavar{b}{\isacharsemicolon}{\kern0pt}\ \isafree{W}\ \isavar{t}{\isacharsemicolon}{\kern0pt}\ {\isasymAnd}\isabound{{\isasymDelta}{\isacharprime}{\kern0pt}}\ \isabound{x}{\isachardot}{\kern0pt}\ {\isasymlbrakk}\isaconst{wfcW}\ \isafree{W}\ \isabound{{\isasymDelta}{\isacharprime}{\kern0pt}}{\isacharsemicolon}{\kern0pt}\ {\isasymAnd}\isabound{{\isasymphi}}{\isachardot}{\kern0pt}\ \isavar{{\isasymDelta}}\ {\isasymturnstile}\ \isabound{{\isasymphi}}\ {\isasymLongrightarrow}\ \isabound{{\isasymDelta}{\isacharprime}{\kern0pt}}\ {\isasymturnstile}\ \isabound{{\isasymphi}}{\isacharsemicolon}{\kern0pt}\ \isabound{{\isasymDelta}{\isacharprime}{\kern0pt}}\ {\isasymturnstile}\ \isafree{sS}\ \isabound{x}{\isacharsemicolon}{\kern0pt}\ \isabound{{\isasymDelta}{\isacharprime}{\kern0pt}}\ {\isasymturnstile}\ \isafree{sMem}\ \isabound{x}\ \isavar{a}{\isasymrbrakk}\ {\isasymLongrightarrow}\ \isabound{{\isasymDelta}{\isacharprime}{\kern0pt}}\ {\isasymturnstile}\ \isafree{sS}\ {\isacharparenleft}{\kern0pt}\isaconst{bsub}\ \isabound{x}\ \isavar{b}{\isacharparenright}{\kern0pt}{\isacharsemicolon}{\kern0pt}\ {\isasymAnd}\isabound{{\isasymDelta}{\isacharprime}{\kern0pt}}\ \isabound{x}{\isachardot}{\kern0pt}\ {\isasymlbrakk}\isaconst{wfcW}\ \isafree{W}\ \isabound{{\isasymDelta}{\isacharprime}{\kern0pt}}{\isacharsemicolon}{\kern0pt}\ {\isasymAnd}\isabound{{\isasymphi}}{\isachardot}{\kern0pt}\ \isavar{{\isasymDelta}}\ {\isasymturnstile}\ \isabound{{\isasymphi}}\ {\isasymLongrightarrow}\ \isabound{{\isasymDelta}{\isacharprime}{\kern0pt}}\ {\isasymturnstile}\ \isabound{{\isasymphi}}{\isacharsemicolon}{\kern0pt}\ \isabound{{\isasymDelta}{\isacharprime}{\kern0pt}}\ {\isasymturnstile}\ \isafree{sS}\ \isabound{x}{\isacharsemicolon}{\kern0pt}\ \isabound{{\isasymDelta}{\isacharprime}{\kern0pt}}\ {\isasymturnstile}\ \isafree{sMem}\ \isabound{x}\ \isavar{a}{\isasymrbrakk}\ {\isasymLongrightarrow}\ \isabound{{\isasymDelta}{\isacharprime}{\kern0pt}}\ {\isasymturnstile}\ \isafree{sMem}\ {\isacharparenleft}{\kern0pt}\isaconst{bsub}\ \isabound{x}\ \isavar{t}{\isacharparenright}{\kern0pt}\ {\isacharparenleft}{\kern0pt}\isaconst{bsub}\ \isabound{x}\ \isavar{b}{\isacharparenright}{\kern0pt}{\isasymrbrakk}\ {\isasymLongrightarrow}\ \isavar{{\isasymDelta}}\ {\isasymturnstile}\ \isafree{sMem}\ {\isacharparenleft}{\kern0pt}\isaconst{gml{\isacharunderscore}{\kern0pt}lam}\ \isavar{a}\ \isavar{t}{\isacharparenright}{\kern0pt}\ {\isacharparenleft}{\kern0pt}\isaconst{gml{\isacharunderscore}{\kern0pt}pi}\ \isavar{a}\ \isavar{b}{\isacharparenright}{\kern0pt}}%
}%
\SNIP{Hybrids-Paper-Statements:thm:gml-pB-B-0}{%
\isakeywordONE{thm}\isamarkupfalse%
\ gml{\isacharunderscore}{\kern0pt}pB{\isacharunderscore}{\kern0pt}B%
\isanewline%
}%
\SNIP{Hybrids-Paper-Statements:thm:gml-pB-B-1}{%
\isa{{\isasymlbrakk}\isaconst{wfcW}\ \isafree{W}\ \isavar{{\isasymDelta}}{\isacharsemicolon}{\kern0pt}\ \isavar{{\isasymDelta}}\ {\isasymturnstile}\ \isafree{sS}\ \isavar{a}{\isacharsemicolon}{\kern0pt}\ \isafree{W}\ \isavar{c}{\isacharsemicolon}{\kern0pt}\ {\isasymAnd}\isabound{{\isasymDelta}{\isacharprime}{\kern0pt}}\ \isabound{x}{\isachardot}{\kern0pt}\ {\isasymlbrakk}\isaconst{wfcW}\ \isafree{W}\ \isabound{{\isasymDelta}{\isacharprime}{\kern0pt}}{\isacharsemicolon}{\kern0pt}\ {\isasymAnd}\isabound{{\isasymphi}}{\isachardot}{\kern0pt}\ \isavar{{\isasymDelta}}\ {\isasymturnstile}\ \isabound{{\isasymphi}}\ {\isasymLongrightarrow}\ \isabound{{\isasymDelta}{\isacharprime}{\kern0pt}}\ {\isasymturnstile}\ \isabound{{\isasymphi}}{\isacharsemicolon}{\kern0pt}\ \isabound{{\isasymDelta}{\isacharprime}{\kern0pt}}\ {\isasymturnstile}\ \isafree{sS}\ \isabound{x}{\isacharsemicolon}{\kern0pt}\ \isabound{{\isasymDelta}{\isacharprime}{\kern0pt}}\ {\isasymturnstile}\ \isafree{sMem}\ \isabound{x}\ \isavar{a}{\isasymrbrakk}\ {\isasymLongrightarrow}\ \isabound{{\isasymDelta}{\isacharprime}{\kern0pt}}\ {\isasymturnstile}\ \isaconst{bsub}\ \isabound{x}\ \isavar{c}\ \isactrlbold B{\isasymrbrakk}\ {\isasymLongrightarrow}\ \isavar{{\isasymDelta}}\ {\isasymturnstile}\ \isaconst{gml{\isacharunderscore}{\kern0pt}pB}\ \isavar{a}\ \isavar{c}\ \isactrlbold B}%
}%
\SNIP{Hybrids-Paper-Statements:thm:gml-pairE-0}{%
\isakeywordONE{thm}\isamarkupfalse%
\ gml{\isacharunderscore}{\kern0pt}pairE%
\isanewline%
}%
\SNIP{Hybrids-Paper-Statements:thm:gml-pairE-1}{%
\isa{{\isasymlbrakk}\isaconst{wfcW}\ \isafree{W}\ \isavar{{\isasymDelta}}{\isacharsemicolon}{\kern0pt}\ \isavar{{\isasymDelta}}\ {\isasymturnstile}\ \isafree{sMem}\ \isavar{z}\ {\isacharparenleft}{\kern0pt}\isafree{sPair}\ \isavar{c}\ \isavar{d}{\isacharparenright}{\kern0pt}{\isacharsemicolon}{\kern0pt}\ \isavar{{\isasymDelta}}\ {\isasymturnstile}\ \isafree{sS}\ \isavar{c}{\isacharsemicolon}{\kern0pt}\ \isavar{{\isasymDelta}}\ {\isasymturnstile}\ \isafree{sS}\ \isavar{d}{\isacharsemicolon}{\kern0pt}\ {\isasymAnd}\isabound{{\isasymDelta}{\isacharprime}{\kern0pt}}{\isachardot}{\kern0pt}\ {\isasymlbrakk}\isaconst{wfcW}\ \isafree{W}\ \isabound{{\isasymDelta}{\isacharprime}{\kern0pt}}{\isacharsemicolon}{\kern0pt}\ {\isasymAnd}\isabound{{\isasymphi}}{\isachardot}{\kern0pt}\ \isavar{{\isasymDelta}}\ {\isasymturnstile}\ \isabound{{\isasymphi}}\ {\isasymLongrightarrow}\ \isabound{{\isasymDelta}{\isacharprime}{\kern0pt}}\ {\isasymturnstile}\ \isabound{{\isasymphi}}{\isacharsemicolon}{\kern0pt}\ \isabound{{\isasymDelta}{\isacharprime}{\kern0pt}}\ {\isasymturnstile}\ \isafree{sEq}\ \isavar{z}\ \isavar{c}{\isasymrbrakk}\ {\isasymLongrightarrow}\ \isabound{{\isasymDelta}{\isacharprime}{\kern0pt}}\ {\isasymturnstile}\ \isavar{G}{\isacharsemicolon}{\kern0pt}\ {\isasymAnd}\isabound{{\isasymDelta}{\isacharprime}{\kern0pt}}{\isachardot}{\kern0pt}\ {\isasymlbrakk}\isaconst{wfcW}\ \isafree{W}\ \isabound{{\isasymDelta}{\isacharprime}{\kern0pt}}{\isacharsemicolon}{\kern0pt}\ {\isasymAnd}\isabound{{\isasymphi}}{\isachardot}{\kern0pt}\ \isavar{{\isasymDelta}}\ {\isasymturnstile}\ \isabound{{\isasymphi}}\ {\isasymLongrightarrow}\ \isabound{{\isasymDelta}{\isacharprime}{\kern0pt}}\ {\isasymturnstile}\ \isabound{{\isasymphi}}{\isacharsemicolon}{\kern0pt}\ \isabound{{\isasymDelta}{\isacharprime}{\kern0pt}}\ {\isasymturnstile}\ \isafree{sEq}\ \isavar{z}\ \isavar{d}{\isasymrbrakk}\ {\isasymLongrightarrow}\ \isabound{{\isasymDelta}{\isacharprime}{\kern0pt}}\ {\isasymturnstile}\ \isavar{G}{\isasymrbrakk}\ {\isasymLongrightarrow}\ \isavar{{\isasymDelta}}\ {\isasymturnstile}\ \isavar{G}}%
}%
\SNIP{Hybrids-Paper-Statements:thm:gml-pi-S-0}{%
\isakeywordONE{thm}\isamarkupfalse%
\ gml{\isacharunderscore}{\kern0pt}pi{\isacharunderscore}{\kern0pt}S%
\isanewline%
}%
\SNIP{Hybrids-Paper-Statements:thm:gml-pi-S-1}{%
\isa{{\isasymlbrakk}\isaconst{wfcW}\ \isafree{W}\ \isavar{{\isasymDelta}}{\isacharsemicolon}{\kern0pt}\ \isavar{{\isasymDelta}}\ {\isasymturnstile}\ \isafree{sS}\ \isavar{a}{\isacharsemicolon}{\kern0pt}\ \isafree{W}\ \isavar{b}{\isacharsemicolon}{\kern0pt}\ {\isasymAnd}\isabound{{\isasymDelta}{\isacharprime}{\kern0pt}}\ \isabound{x}{\isachardot}{\kern0pt}\ {\isasymlbrakk}\isaconst{wfcW}\ \isafree{W}\ \isabound{{\isasymDelta}{\isacharprime}{\kern0pt}}{\isacharsemicolon}{\kern0pt}\ {\isasymAnd}\isabound{{\isasymphi}}{\isachardot}{\kern0pt}\ \isavar{{\isasymDelta}}\ {\isasymturnstile}\ \isabound{{\isasymphi}}\ {\isasymLongrightarrow}\ \isabound{{\isasymDelta}{\isacharprime}{\kern0pt}}\ {\isasymturnstile}\ \isabound{{\isasymphi}}{\isacharsemicolon}{\kern0pt}\ \isabound{{\isasymDelta}{\isacharprime}{\kern0pt}}\ {\isasymturnstile}\ \isafree{sS}\ \isabound{x}{\isacharsemicolon}{\kern0pt}\ \isabound{{\isasymDelta}{\isacharprime}{\kern0pt}}\ {\isasymturnstile}\ \isafree{sMem}\ \isabound{x}\ \isavar{a}{\isasymrbrakk}\ {\isasymLongrightarrow}\ \isabound{{\isasymDelta}{\isacharprime}{\kern0pt}}\ {\isasymturnstile}\ \isafree{sS}\ {\isacharparenleft}{\kern0pt}\isaconst{bsub}\ \isabound{x}\ \isavar{b}{\isacharparenright}{\kern0pt}{\isasymrbrakk}\ {\isasymLongrightarrow}\ \isavar{{\isasymDelta}}\ {\isasymturnstile}\ \isafree{sS}\ {\isacharparenleft}{\kern0pt}\isaconst{gml{\isacharunderscore}{\kern0pt}pi}\ \isavar{a}\ \isavar{b}{\isacharparenright}{\kern0pt}}%
}%
\SNIP{Hybrids-Paper-Statements:thm:gml-pi-cong-0}{%
\isakeywordONE{thm}\isamarkupfalse%
\ gml{\isacharunderscore}{\kern0pt}pi{\isacharunderscore}{\kern0pt}cong%
\isanewline%
}%
\SNIP{Hybrids-Paper-Statements:thm:gml-pi-cong-1}{%
\isa{{\isasymlbrakk}\isaconst{wfcW}\ \isafree{W}\ \isavar{{\isasymDelta}}{\isacharsemicolon}{\kern0pt}\ \isavar{{\isasymDelta}}\ {\isasymturnstile}\ \isafree{sEq}\ \isavar{a}\ \isavar{a{\isacharprime}{\kern0pt}}{\isacharsemicolon}{\kern0pt}\ \isafree{W}\ \isavar{b}{\isacharsemicolon}{\kern0pt}\ \isafree{W}\ \isavar{b{\isacharprime}{\kern0pt}}{\isacharsemicolon}{\kern0pt}\ {\isasymAnd}\isabound{{\isasymDelta}{\isacharprime}{\kern0pt}}\ \isabound{x}{\isachardot}{\kern0pt}\ {\isasymlbrakk}\isaconst{wfcW}\ \isafree{W}\ \isabound{{\isasymDelta}{\isacharprime}{\kern0pt}}{\isacharsemicolon}{\kern0pt}\ {\isasymAnd}\isabound{{\isasymphi}}{\isachardot}{\kern0pt}\ \isavar{{\isasymDelta}}\ {\isasymturnstile}\ \isabound{{\isasymphi}}\ {\isasymLongrightarrow}\ \isabound{{\isasymDelta}{\isacharprime}{\kern0pt}}\ {\isasymturnstile}\ \isabound{{\isasymphi}}{\isacharsemicolon}{\kern0pt}\ \isabound{{\isasymDelta}{\isacharprime}{\kern0pt}}\ {\isasymturnstile}\ \isafree{sS}\ \isabound{x}{\isacharsemicolon}{\kern0pt}\ \isabound{{\isasymDelta}{\isacharprime}{\kern0pt}}\ {\isasymturnstile}\ \isafree{sMem}\ \isabound{x}\ \isavar{a}{\isasymrbrakk}\ {\isasymLongrightarrow}\ \isabound{{\isasymDelta}{\isacharprime}{\kern0pt}}\ {\isasymturnstile}\ \isafree{sS}\ {\isacharparenleft}{\kern0pt}\isaconst{bsub}\ \isabound{x}\ \isavar{b}{\isacharparenright}{\kern0pt}{\isacharsemicolon}{\kern0pt}\ {\isasymAnd}\isabound{{\isasymDelta}{\isacharprime}{\kern0pt}}\ \isabound{x}{\isachardot}{\kern0pt}\ {\isasymlbrakk}\isaconst{wfcW}\ \isafree{W}\ \isabound{{\isasymDelta}{\isacharprime}{\kern0pt}}{\isacharsemicolon}{\kern0pt}\ {\isasymAnd}\isabound{{\isasymphi}}{\isachardot}{\kern0pt}\ \isavar{{\isasymDelta}}\ {\isasymturnstile}\ \isabound{{\isasymphi}}\ {\isasymLongrightarrow}\ \isabound{{\isasymDelta}{\isacharprime}{\kern0pt}}\ {\isasymturnstile}\ \isabound{{\isasymphi}}{\isacharsemicolon}{\kern0pt}\ \isabound{{\isasymDelta}{\isacharprime}{\kern0pt}}\ {\isasymturnstile}\ \isafree{sS}\ \isabound{x}{\isacharsemicolon}{\kern0pt}\ \isabound{{\isasymDelta}{\isacharprime}{\kern0pt}}\ {\isasymturnstile}\ \isafree{sMem}\ \isabound{x}\ \isavar{a{\isacharprime}{\kern0pt}}{\isasymrbrakk}\ {\isasymLongrightarrow}\ \isabound{{\isasymDelta}{\isacharprime}{\kern0pt}}\ {\isasymturnstile}\ \isafree{sS}\ {\isacharparenleft}{\kern0pt}\isaconst{bsub}\ \isabound{x}\ \isavar{b{\isacharprime}{\kern0pt}}{\isacharparenright}{\kern0pt}{\isacharsemicolon}{\kern0pt}\ {\isasymAnd}\isabound{{\isasymDelta}{\isacharprime}{\kern0pt}}\ \isabound{x}{\isachardot}{\kern0pt}\ {\isasymlbrakk}\isaconst{wfcW}\ \isafree{W}\ \isabound{{\isasymDelta}{\isacharprime}{\kern0pt}}{\isacharsemicolon}{\kern0pt}\ {\isasymAnd}\isabound{{\isasymphi}}{\isachardot}{\kern0pt}\ \isavar{{\isasymDelta}}\ {\isasymturnstile}\ \isabound{{\isasymphi}}\ {\isasymLongrightarrow}\ \isabound{{\isasymDelta}{\isacharprime}{\kern0pt}}\ {\isasymturnstile}\ \isabound{{\isasymphi}}{\isacharsemicolon}{\kern0pt}\ \isabound{{\isasymDelta}{\isacharprime}{\kern0pt}}\ {\isasymturnstile}\ \isafree{sS}\ \isabound{x}{\isacharsemicolon}{\kern0pt}\ \isabound{{\isasymDelta}{\isacharprime}{\kern0pt}}\ {\isasymturnstile}\ \isafree{sMem}\ \isabound{x}\ \isavar{a}{\isasymrbrakk}\ {\isasymLongrightarrow}\ \isabound{{\isasymDelta}{\isacharprime}{\kern0pt}}\ {\isasymturnstile}\ \isafree{sEq}\ {\isacharparenleft}{\kern0pt}\isaconst{bsub}\ \isabound{x}\ \isavar{b}{\isacharparenright}{\kern0pt}\ {\isacharparenleft}{\kern0pt}\isaconst{bsub}\ \isabound{x}\ \isavar{b{\isacharprime}{\kern0pt}}{\isacharparenright}{\kern0pt}{\isasymrbrakk}\ {\isasymLongrightarrow}\ \isavar{{\isasymDelta}}\ {\isasymturnstile}\ \isafree{sEq}\ {\isacharparenleft}{\kern0pt}\isaconst{gml{\isacharunderscore}{\kern0pt}pi}\ \isavar{a}\ \isavar{b}{\isacharparenright}{\kern0pt}\ {\isacharparenleft}{\kern0pt}\isaconst{gml{\isacharunderscore}{\kern0pt}pi}\ \isavar{a{\isacharprime}{\kern0pt}}\ \isavar{b{\isacharprime}{\kern0pt}}{\isacharparenright}{\kern0pt}}%
}%
\SNIP{Hybrids-Paper-Statements:thm:gml-pi-memD-0}{%
\isakeywordONE{thm}\isamarkupfalse%
\ gml{\isacharunderscore}{\kern0pt}pi{\isacharunderscore}{\kern0pt}memD%
\isanewline%
}%
\SNIP{Hybrids-Paper-Statements:thm:gml-pi-memD-1}{%
\isa{{\isasymlbrakk}\isaconst{wfcW}\ \isafree{W}\ \isavar{{\isasymDelta}}{\isacharsemicolon}{\kern0pt}\ \isavar{{\isasymDelta}}\ {\isasymturnstile}\ \isafree{sS}\ \isavar{a}{\isacharsemicolon}{\kern0pt}\ \isafree{W}\ \isavar{b}{\isacharsemicolon}{\kern0pt}\ {\isasymAnd}\isabound{{\isasymDelta}{\isacharprime}{\kern0pt}}\ \isabound{x}{\isachardot}{\kern0pt}\ {\isasymlbrakk}\isaconst{wfcW}\ \isafree{W}\ \isabound{{\isasymDelta}{\isacharprime}{\kern0pt}}{\isacharsemicolon}{\kern0pt}\ {\isasymAnd}\isabound{{\isasymphi}}{\isachardot}{\kern0pt}\ \isavar{{\isasymDelta}}\ {\isasymturnstile}\ \isabound{{\isasymphi}}\ {\isasymLongrightarrow}\ \isabound{{\isasymDelta}{\isacharprime}{\kern0pt}}\ {\isasymturnstile}\ \isabound{{\isasymphi}}{\isacharsemicolon}{\kern0pt}\ \isabound{{\isasymDelta}{\isacharprime}{\kern0pt}}\ {\isasymturnstile}\ \isafree{sS}\ \isabound{x}{\isacharsemicolon}{\kern0pt}\ \isabound{{\isasymDelta}{\isacharprime}{\kern0pt}}\ {\isasymturnstile}\ \isafree{sMem}\ \isabound{x}\ \isavar{a}{\isasymrbrakk}\ {\isasymLongrightarrow}\ \isabound{{\isasymDelta}{\isacharprime}{\kern0pt}}\ {\isasymturnstile}\ \isafree{sS}\ {\isacharparenleft}{\kern0pt}\isaconst{bsub}\ \isabound{x}\ \isavar{b}{\isacharparenright}{\kern0pt}{\isacharsemicolon}{\kern0pt}\ \isavar{{\isasymDelta}}\ {\isasymturnstile}\ \isafree{sMem}\ \isavar{f}\ {\isacharparenleft}{\kern0pt}\isaconst{gml{\isacharunderscore}{\kern0pt}pi}\ \isavar{a}\ \isavar{b}{\isacharparenright}{\kern0pt}{\isasymrbrakk}\ {\isasymLongrightarrow}\ \isavar{{\isasymDelta}}\ {\isasymturnstile}\ \isafree{sS}\ \isavar{f}\isasep\isanewline%
}%
\SNIP{Hybrids-Paper-Statements:thm:gml-pi-memD-2}{%
{\isasymlbrakk}\isaconst{wfcW}\ \isafree{W}\ \isavar{{\isasymDelta}}{\isacharsemicolon}{\kern0pt}\ \isavar{{\isasymDelta}}\ {\isasymturnstile}\ \isafree{sS}\ \isavar{a}{\isacharsemicolon}{\kern0pt}\ \isafree{W}\ \isavar{b}{\isacharsemicolon}{\kern0pt}\ {\isasymAnd}\isabound{{\isasymDelta}{\isacharprime}{\kern0pt}}\ \isabound{x}{\isachardot}{\kern0pt}\ {\isasymlbrakk}\isaconst{wfcW}\ \isafree{W}\ \isabound{{\isasymDelta}{\isacharprime}{\kern0pt}}{\isacharsemicolon}{\kern0pt}\ {\isasymAnd}\isabound{{\isasymphi}}{\isachardot}{\kern0pt}\ \isavar{{\isasymDelta}}\ {\isasymturnstile}\ \isabound{{\isasymphi}}\ {\isasymLongrightarrow}\ \isabound{{\isasymDelta}{\isacharprime}{\kern0pt}}\ {\isasymturnstile}\ \isabound{{\isasymphi}}{\isacharsemicolon}{\kern0pt}\ \isabound{{\isasymDelta}{\isacharprime}{\kern0pt}}\ {\isasymturnstile}\ \isafree{sS}\ \isabound{x}{\isacharsemicolon}{\kern0pt}\ \isabound{{\isasymDelta}{\isacharprime}{\kern0pt}}\ {\isasymturnstile}\ \isafree{sMem}\ \isabound{x}\ \isavar{a}{\isasymrbrakk}\ {\isasymLongrightarrow}\ \isabound{{\isasymDelta}{\isacharprime}{\kern0pt}}\ {\isasymturnstile}\ \isafree{sS}\ {\isacharparenleft}{\kern0pt}\isaconst{bsub}\ \isabound{x}\ \isavar{b}{\isacharparenright}{\kern0pt}{\isacharsemicolon}{\kern0pt}\ \isavar{{\isasymDelta}}\ {\isasymturnstile}\ \isafree{sMem}\ \isavar{f}\ {\isacharparenleft}{\kern0pt}\isaconst{gml{\isacharunderscore}{\kern0pt}pi}\ \isavar{a}\ \isavar{b}{\isacharparenright}{\kern0pt}{\isasymrbrakk}\ {\isasymLongrightarrow}\ \isavar{{\isasymDelta}}\ {\isasymturnstile}\ \isaconst{sSub}\ \isavar{f}\ {\isacharparenleft}{\kern0pt}\isaconst{gml{\isacharunderscore}{\kern0pt}sig}\ \isavar{a}\ \isavar{b}{\isacharparenright}{\kern0pt}\isasep\isanewline%
}%
\SNIP{Hybrids-Paper-Statements:thm:gml-pi-memD-3}{%
{\isasymlbrakk}\isaconst{wfcW}\ \isafree{W}\ \isavar{{\isasymDelta}}{\isacharsemicolon}{\kern0pt}\ \isavar{{\isasymDelta}}\ {\isasymturnstile}\ \isafree{sS}\ \isavar{a}{\isacharsemicolon}{\kern0pt}\ \isafree{W}\ \isavar{b}{\isacharsemicolon}{\kern0pt}\ {\isasymAnd}\isabound{{\isasymDelta}{\isacharprime}{\kern0pt}}\ \isabound{x}{\isachardot}{\kern0pt}\ {\isasymlbrakk}\isaconst{wfcW}\ \isafree{W}\ \isabound{{\isasymDelta}{\isacharprime}{\kern0pt}}{\isacharsemicolon}{\kern0pt}\ {\isasymAnd}\isabound{{\isasymphi}}{\isachardot}{\kern0pt}\ \isavar{{\isasymDelta}}\ {\isasymturnstile}\ \isabound{{\isasymphi}}\ {\isasymLongrightarrow}\ \isabound{{\isasymDelta}{\isacharprime}{\kern0pt}}\ {\isasymturnstile}\ \isabound{{\isasymphi}}{\isacharsemicolon}{\kern0pt}\ \isabound{{\isasymDelta}{\isacharprime}{\kern0pt}}\ {\isasymturnstile}\ \isafree{sS}\ \isabound{x}{\isacharsemicolon}{\kern0pt}\ \isabound{{\isasymDelta}{\isacharprime}{\kern0pt}}\ {\isasymturnstile}\ \isafree{sMem}\ \isabound{x}\ \isavar{a}{\isasymrbrakk}\ {\isasymLongrightarrow}\ \isabound{{\isasymDelta}{\isacharprime}{\kern0pt}}\ {\isasymturnstile}\ \isafree{sS}\ {\isacharparenleft}{\kern0pt}\isaconst{bsub}\ \isabound{x}\ \isavar{b}{\isacharparenright}{\kern0pt}{\isacharsemicolon}{\kern0pt}\ \isavar{{\isasymDelta}}\ {\isasymturnstile}\ \isafree{sMem}\ \isavar{f}\ {\isacharparenleft}{\kern0pt}\isaconst{gml{\isacharunderscore}{\kern0pt}pi}\ \isavar{a}\ \isavar{b}{\isacharparenright}{\kern0pt}{\isasymrbrakk}\ {\isasymLongrightarrow}\ \isavar{{\isasymDelta}}\ {\isasymturnstile}\ \isaconst{gml{\isacharunderscore}{\kern0pt}tot}\ \isavar{a}\ \isavar{f}\isasep\isanewline%
}%
\SNIP{Hybrids-Paper-Statements:thm:gml-pi-memD-4}{%
{\isasymlbrakk}\isaconst{wfcW}\ \isafree{W}\ \isavar{{\isasymDelta}}{\isacharsemicolon}{\kern0pt}\ \isavar{{\isasymDelta}}\ {\isasymturnstile}\ \isafree{sS}\ \isavar{a}{\isacharsemicolon}{\kern0pt}\ \isafree{W}\ \isavar{b}{\isacharsemicolon}{\kern0pt}\ {\isasymAnd}\isabound{{\isasymDelta}{\isacharprime}{\kern0pt}}\ \isabound{x}{\isachardot}{\kern0pt}\ {\isasymlbrakk}\isaconst{wfcW}\ \isafree{W}\ \isabound{{\isasymDelta}{\isacharprime}{\kern0pt}}{\isacharsemicolon}{\kern0pt}\ {\isasymAnd}\isabound{{\isasymphi}}{\isachardot}{\kern0pt}\ \isavar{{\isasymDelta}}\ {\isasymturnstile}\ \isabound{{\isasymphi}}\ {\isasymLongrightarrow}\ \isabound{{\isasymDelta}{\isacharprime}{\kern0pt}}\ {\isasymturnstile}\ \isabound{{\isasymphi}}{\isacharsemicolon}{\kern0pt}\ \isabound{{\isasymDelta}{\isacharprime}{\kern0pt}}\ {\isasymturnstile}\ \isafree{sS}\ \isabound{x}{\isacharsemicolon}{\kern0pt}\ \isabound{{\isasymDelta}{\isacharprime}{\kern0pt}}\ {\isasymturnstile}\ \isafree{sMem}\ \isabound{x}\ \isavar{a}{\isasymrbrakk}\ {\isasymLongrightarrow}\ \isabound{{\isasymDelta}{\isacharprime}{\kern0pt}}\ {\isasymturnstile}\ \isafree{sS}\ {\isacharparenleft}{\kern0pt}\isaconst{bsub}\ \isabound{x}\ \isavar{b}{\isacharparenright}{\kern0pt}{\isacharsemicolon}{\kern0pt}\ \isavar{{\isasymDelta}}\ {\isasymturnstile}\ \isafree{sMem}\ \isavar{f}\ {\isacharparenleft}{\kern0pt}\isaconst{gml{\isacharunderscore}{\kern0pt}pi}\ \isavar{a}\ \isavar{b}{\isacharparenright}{\kern0pt}{\isasymrbrakk}\ {\isasymLongrightarrow}\ \isavar{{\isasymDelta}}\ {\isasymturnstile}\ \isaconst{gml{\isacharunderscore}{\kern0pt}fun}\ \isavar{a}\ \isavar{f}}%
}%
\SNIP{Hybrids-Paper-Statements:thm:gml-pi-transfer-0}{%
\isakeywordONE{thm}\isamarkupfalse%
\ gml{\isacharunderscore}{\kern0pt}pi{\isacharunderscore}{\kern0pt}transfer%
\isanewline%
}%
\SNIP{Hybrids-Paper-Statements:thm:gml-pi-transfer-1}{%
\isa{{\isasymlbrakk}\isaconst{wfcW}\ \isafree{W}\ \isavar{{\isasymDelta}}{\isacharsemicolon}{\kern0pt}\ \isavar{{\isasymDelta}}\ {\isasymturnstile}\ \isafree{sEq}\ \isavar{a}\ \isavar{a{\isacharprime}{\kern0pt}}{\isacharsemicolon}{\kern0pt}\ \isafree{W}\ \isavar{b}{\isacharsemicolon}{\kern0pt}\ \isafree{W}\ \isavar{b{\isacharprime}{\kern0pt}}{\isacharsemicolon}{\kern0pt}\ {\isasymAnd}\isabound{{\isasymDelta}{\isacharprime}{\kern0pt}}\ \isabound{x}{\isachardot}{\kern0pt}\ {\isasymlbrakk}\isaconst{wfcW}\ \isafree{W}\ \isabound{{\isasymDelta}{\isacharprime}{\kern0pt}}{\isacharsemicolon}{\kern0pt}\ {\isasymAnd}\isabound{{\isasymphi}}{\isachardot}{\kern0pt}\ \isavar{{\isasymDelta}}\ {\isasymturnstile}\ \isabound{{\isasymphi}}\ {\isasymLongrightarrow}\ \isabound{{\isasymDelta}{\isacharprime}{\kern0pt}}\ {\isasymturnstile}\ \isabound{{\isasymphi}}{\isacharsemicolon}{\kern0pt}\ \isabound{{\isasymDelta}{\isacharprime}{\kern0pt}}\ {\isasymturnstile}\ \isafree{sS}\ \isabound{x}{\isacharsemicolon}{\kern0pt}\ \isabound{{\isasymDelta}{\isacharprime}{\kern0pt}}\ {\isasymturnstile}\ \isafree{sMem}\ \isabound{x}\ \isavar{a}{\isasymrbrakk}\ {\isasymLongrightarrow}\ \isabound{{\isasymDelta}{\isacharprime}{\kern0pt}}\ {\isasymturnstile}\ \isafree{sS}\ {\isacharparenleft}{\kern0pt}\isaconst{bsub}\ \isabound{x}\ \isavar{b}{\isacharparenright}{\kern0pt}{\isacharsemicolon}{\kern0pt}\ {\isasymAnd}\isabound{{\isasymDelta}{\isacharprime}{\kern0pt}}\ \isabound{x}{\isachardot}{\kern0pt}\ {\isasymlbrakk}\isaconst{wfcW}\ \isafree{W}\ \isabound{{\isasymDelta}{\isacharprime}{\kern0pt}}{\isacharsemicolon}{\kern0pt}\ {\isasymAnd}\isabound{{\isasymphi}}{\isachardot}{\kern0pt}\ \isavar{{\isasymDelta}}\ {\isasymturnstile}\ \isabound{{\isasymphi}}\ {\isasymLongrightarrow}\ \isabound{{\isasymDelta}{\isacharprime}{\kern0pt}}\ {\isasymturnstile}\ \isabound{{\isasymphi}}{\isacharsemicolon}{\kern0pt}\ \isabound{{\isasymDelta}{\isacharprime}{\kern0pt}}\ {\isasymturnstile}\ \isafree{sS}\ \isabound{x}{\isacharsemicolon}{\kern0pt}\ \isabound{{\isasymDelta}{\isacharprime}{\kern0pt}}\ {\isasymturnstile}\ \isafree{sMem}\ \isabound{x}\ \isavar{a{\isacharprime}{\kern0pt}}{\isasymrbrakk}\ {\isasymLongrightarrow}\ \isabound{{\isasymDelta}{\isacharprime}{\kern0pt}}\ {\isasymturnstile}\ \isafree{sS}\ {\isacharparenleft}{\kern0pt}\isaconst{bsub}\ \isabound{x}\ \isavar{b{\isacharprime}{\kern0pt}}{\isacharparenright}{\kern0pt}{\isacharsemicolon}{\kern0pt}\ {\isasymAnd}\isabound{{\isasymDelta}{\isacharprime}{\kern0pt}}\ \isabound{x}{\isachardot}{\kern0pt}\ {\isasymlbrakk}\isaconst{wfcW}\ \isafree{W}\ \isabound{{\isasymDelta}{\isacharprime}{\kern0pt}}{\isacharsemicolon}{\kern0pt}\ {\isasymAnd}\isabound{{\isasymphi}}{\isachardot}{\kern0pt}\ \isavar{{\isasymDelta}}\ {\isasymturnstile}\ \isabound{{\isasymphi}}\ {\isasymLongrightarrow}\ \isabound{{\isasymDelta}{\isacharprime}{\kern0pt}}\ {\isasymturnstile}\ \isabound{{\isasymphi}}{\isacharsemicolon}{\kern0pt}\ \isabound{{\isasymDelta}{\isacharprime}{\kern0pt}}\ {\isasymturnstile}\ \isafree{sS}\ \isabound{x}{\isacharsemicolon}{\kern0pt}\ \isabound{{\isasymDelta}{\isacharprime}{\kern0pt}}\ {\isasymturnstile}\ \isafree{sMem}\ \isabound{x}\ \isavar{a}{\isasymrbrakk}\ {\isasymLongrightarrow}\ \isabound{{\isasymDelta}{\isacharprime}{\kern0pt}}\ {\isasymturnstile}\ \isafree{sEq}\ {\isacharparenleft}{\kern0pt}\isaconst{bsub}\ \isabound{x}\ \isavar{b}{\isacharparenright}{\kern0pt}\ {\isacharparenleft}{\kern0pt}\isaconst{bsub}\ \isabound{x}\ \isavar{b{\isacharprime}{\kern0pt}}{\isacharparenright}{\kern0pt}{\isacharsemicolon}{\kern0pt}\ \isaconst{wfcW}\ \isafree{W}\ \isavar{{\isasymDelta}{\isadigit{1}}{\isachardot}{\kern0pt}{\isadigit{0}}}{\isacharsemicolon}{\kern0pt}\ {\isasymAnd}\isabound{{\isasymphi}}{\isachardot}{\kern0pt}\ \isavar{{\isasymDelta}}\ {\isasymturnstile}\ \isabound{{\isasymphi}}\ {\isasymLongrightarrow}\ \isavar{{\isasymDelta}{\isadigit{1}}{\isachardot}{\kern0pt}{\isadigit{0}}}\ {\isasymturnstile}\ \isabound{{\isasymphi}}{\isacharsemicolon}{\kern0pt}\ \isavar{{\isasymDelta}{\isadigit{1}}{\isachardot}{\kern0pt}{\isadigit{0}}}\ {\isasymturnstile}\ \isafree{sMem}\ \isavar{f}\ {\isacharparenleft}{\kern0pt}\isaconst{gml{\isacharunderscore}{\kern0pt}pi}\ \isavar{a}\ \isavar{b}{\isacharparenright}{\kern0pt}{\isasymrbrakk}\ {\isasymLongrightarrow}\ \isavar{{\isasymDelta}{\isadigit{1}}{\isachardot}{\kern0pt}{\isadigit{0}}}\ {\isasymturnstile}\ \isafree{sMem}\ \isavar{f}\ {\isacharparenleft}{\kern0pt}\isaconst{gml{\isacharunderscore}{\kern0pt}pi}\ \isavar{a{\isacharprime}{\kern0pt}}\ \isavar{b{\isacharprime}{\kern0pt}}{\isacharparenright}{\kern0pt}}%
}%
\SNIP{Hybrids-Paper-Statements:thm:gtg-A-T-0}{%
\isakeywordONE{thm}\isamarkupfalse%
\ gtg{\isacharunderscore}{\kern0pt}A{\isacharunderscore}{\kern0pt}T%
\isanewline%
}%
\SNIP{Hybrids-Paper-Statements:thm:gtg-A-T-1}{%
\isa{{\isasymlbrakk}\isaconst{wfcW}\ \isafree{W}\ \isavar{{\isasymGamma}}{\isacharsemicolon}{\kern0pt}\ \isavar{{\isasymGamma}}\ {\isasymturnstile}\ \isaconst{gtg{\isacharunderscore}{\kern0pt}A}{\isasymrbrakk}\ {\isasymLongrightarrow}\ \isavar{{\isasymGamma}}\ {\isasymturnstile}\ \isaconst{gtg{\isacharunderscore}{\kern0pt}T}\ \isavar{k}}%
}%
\SNIP{Hybrids-Paper-Statements:thm:gtg-A-rule-0}{%
\isakeywordONE{thm}\isamarkupfalse%
\ gtg{\isacharunderscore}{\kern0pt}A{\isacharunderscore}{\kern0pt}rule%
\isanewline%
}%
\SNIP{Hybrids-Paper-Statements:thm:gtg-A-rule-1}{%
\isa{{\isasymlbrakk}\isavar{{\isasymGamma}}\ {\isasymturnstile}\ \isaconst{gtg{\isacharunderscore}{\kern0pt}A}{\isacharsemicolon}{\kern0pt}\ \isavar{{\isasymGamma}}\ {\isasymturnstile}\ \isafree{sS}\ \isavar{x}{\isasymrbrakk}\ {\isasymLongrightarrow}\ \isavar{{\isasymGamma}}\ {\isasymturnstile}\ \isaconst{sEx}\ {\isacharparenleft}{\kern0pt}\isaconst{gtg{\isacharunderscore}{\kern0pt}uRfL}\ \isavar{x}{\isacharparenright}{\kern0pt}}%
}%
\SNIP{Hybrids-Paper-Statements:thm:gtg-T0-rel-gen-0}{%
\isakeywordONE{thm}\isamarkupfalse%
\ gtg{\isacharunderscore}{\kern0pt}T{\isadigit{0}}{\isacharunderscore}{\kern0pt}rel{\isacharunderscore}{\kern0pt}gen%
\isanewline%
}%
\SNIP{Hybrids-Paper-Statements:thm:gtg-T0-rel-gen-1}{%
\isa{{\isasymlbrakk}\isaconst{wfcW}\ \isafree{W}\ \isavar{{\isasymGamma}}{\isacharsemicolon}{\kern0pt}\ \isavar{{\isasymGamma}}\ {\isasymturnstile}\ \isaconst{gtg{\isacharunderscore}{\kern0pt}T}\ {\isadigit{0}}{\isacharsemicolon}{\kern0pt}\ {\isasymAnd}\isabound{{\isasymDelta}}\ \isabound{V}{\isachardot}{\kern0pt}\ {\isasymlbrakk}\isaconst{wfcW}\ \isafree{W}\ \isabound{{\isasymDelta}}{\isacharsemicolon}{\kern0pt}\ \isabound{{\isasymDelta}}\ {\isasymturnstile}\ \isafree{sS}\ \isabound{V}{\isacharsemicolon}{\kern0pt}\ \isabound{{\isasymDelta}}\ {\isasymturnstile}\ \isaconst{gml{\isacharunderscore}{\kern0pt}Univ{\isadigit{0}}}\ \isabound{V}{\isasymrbrakk}\ {\isasymLongrightarrow}\ \isabound{{\isasymDelta}}\ {\isasymturnstile}\ \isaconst{gzms}\ {\isacharbrackleft}{\kern0pt}\isabound{V}{\isacharbrackright}{\kern0pt}\ {\isasymdownharpoonleft}\ \isaconst{gz{\isacharunderscore}{\kern0pt}tr}\ {\isacharparenleft}{\kern0pt}\isaconst{gtg{\isacharunderscore}{\kern0pt}rz}\ {\isadigit{0}}\ \isavar{ax}{\isacharparenright}{\kern0pt}{\isasymrbrakk}\ {\isasymLongrightarrow}\ \isavar{{\isasymGamma}}\ {\isasymturnstile}\ \isaconst{gz{\isacharunderscore}{\kern0pt}tr}\ {\isacharparenleft}{\kern0pt}\isaconst{gtg{\isacharunderscore}{\kern0pt}cRM{\isadigit{1}}}\ \isavar{ax}{\isacharparenright}{\kern0pt}}%
}%
\SNIP{Hybrids-Paper-Statements:thm:gtg-T-mono-0}{%
\isakeywordONE{thm}\isamarkupfalse%
\ gtg{\isacharunderscore}{\kern0pt}T{\isacharunderscore}{\kern0pt}mono%
\isanewline%
}%
\SNIP{Hybrids-Paper-Statements:thm:gtg-T-mono-1}{%
\isa{{\isasymlbrakk}\isaconst{wfcW}\ \isafree{W}\ \isavar{{\isasymGamma}}{\isacharsemicolon}{\kern0pt}\ \isavar{j}\ {\isasymle}\ \isavar{k}{\isacharsemicolon}{\kern0pt}\ \isavar{{\isasymGamma}}\ {\isasymturnstile}\ \isaconst{gtg{\isacharunderscore}{\kern0pt}T}\ \isavar{k}{\isasymrbrakk}\ {\isasymLongrightarrow}\ \isavar{{\isasymGamma}}\ {\isasymturnstile}\ \isaconst{gtg{\isacharunderscore}{\kern0pt}T}\ \isavar{j}}%
}%
\SNIP{Hybrids-Paper-Statements:thm:gml-pidec-0}{%
\isakeywordONE{thm}\isamarkupfalse%
\ gml{\isacharunderscore}{\kern0pt}pidec%
\isanewline%
}%
\SNIP{Hybrids-Paper-Statements:thm:gml-pidec-1}{%
\isa{{\isasymlbrakk}\isaconst{wfcW}\ \isafree{W}\ \isavar{{\isasymDelta}}{\isacharsemicolon}{\kern0pt}\ \isavar{{\isasymDelta}}\ {\isasymturnstile}\ \isafree{sS}\ \isavar{a}{\isacharsemicolon}{\kern0pt}\ \isavar{{\isasymDelta}}\ {\isasymturnstile}\ \isafree{sS}\ \isavar{s}{\isacharsemicolon}{\kern0pt}\ \isaconst{wfcW}\ \isafree{W}\ \isavar{{\isasymDelta}{\isacharprime}{\kern0pt}}{\isacharsemicolon}{\kern0pt}\ {\isasymAnd}\isabound{{\isasymphi}}{\isachardot}{\kern0pt}\ \isavar{{\isasymDelta}}\ {\isasymturnstile}\ \isabound{{\isasymphi}}\ {\isasymLongrightarrow}\ \isavar{{\isasymDelta}{\isacharprime}{\kern0pt}}\ {\isasymturnstile}\ \isabound{{\isasymphi}}{\isacharsemicolon}{\kern0pt}\ \isavar{{\isasymDelta}{\isacharprime}{\kern0pt}}\ {\isasymturnstile}\ \isafree{sS}\ \isavar{x}{\isacharsemicolon}{\kern0pt}\ \isavar{{\isasymDelta}{\isacharprime}{\kern0pt}}\ {\isasymturnstile}\ \isafree{sMem}\ \isavar{x}\ {\isacharparenleft}{\kern0pt}\isafree{sPow}\ \isavar{s}{\isacharparenright}{\kern0pt}{\isasymrbrakk}\ {\isasymLongrightarrow}\ \isavar{{\isasymDelta}{\isacharprime}{\kern0pt}}\ {\isasymturnstile}\ \isaconst{bsub}\ \isavar{x}\ {\isacharparenleft}{\kern0pt}\isaconst{gml{\isacharunderscore}{\kern0pt}fn}\ {\isacharparenleft}{\kern0pt}{\isasymupharpoonleft}\isavar{a}{\isacharparenright}{\kern0pt}\ \isactrlbold v\isactrlsub {\isadigit{0}}{\isacharparenright}{\kern0pt}\ \isactrlbold B}%
}%
\SNIP{Hybrids-Paper-Statements:thm:gml-repE-0}{%
\isakeywordONE{thm}\isamarkupfalse%
\ gml{\isacharunderscore}{\kern0pt}repE%
\isanewline%
}%
\SNIP{Hybrids-Paper-Statements:thm:gml-repE-1}{%
\isa{{\isasymlbrakk}\isaconst{wfcW}\ \isafree{W}\ \isavar{{\isasymDelta}}{\isacharsemicolon}{\kern0pt}\ \isavar{{\isasymDelta}}\ {\isasymturnstile}\ \isafree{sS}\ \isavar{a}{\isacharsemicolon}{\kern0pt}\ \isafree{W}\ \isavar{c}{\isacharsemicolon}{\kern0pt}\ {\isasymAnd}\isabound{{\isasymDelta}{\isacharprime}{\kern0pt}}\ \isabound{x}{\isachardot}{\kern0pt}\ {\isasymlbrakk}\isaconst{wfcW}\ \isafree{W}\ \isabound{{\isasymDelta}{\isacharprime}{\kern0pt}}{\isacharsemicolon}{\kern0pt}\ {\isasymAnd}\isabound{{\isasymphi}}{\isachardot}{\kern0pt}\ \isavar{{\isasymDelta}}\ {\isasymturnstile}\ \isabound{{\isasymphi}}\ {\isasymLongrightarrow}\ \isabound{{\isasymDelta}{\isacharprime}{\kern0pt}}\ {\isasymturnstile}\ \isabound{{\isasymphi}}{\isacharsemicolon}{\kern0pt}\ \isabound{{\isasymDelta}{\isacharprime}{\kern0pt}}\ {\isasymturnstile}\ \isafree{sS}\ \isabound{x}{\isacharsemicolon}{\kern0pt}\ \isabound{{\isasymDelta}{\isacharprime}{\kern0pt}}\ {\isasymturnstile}\ \isafree{sMem}\ \isabound{x}\ \isavar{a}{\isasymrbrakk}\ {\isasymLongrightarrow}\ \isabound{{\isasymDelta}{\isacharprime}{\kern0pt}}\ {\isasymturnstile}\ \isafree{sS}\ {\isacharparenleft}{\kern0pt}\isaconst{bsub}\ \isabound{x}\ \isavar{c}{\isacharparenright}{\kern0pt}{\isacharsemicolon}{\kern0pt}\ \isavar{{\isasymDelta}}\ {\isasymturnstile}\ \isafree{sMem}\ \isavar{z}\ {\isacharparenleft}{\kern0pt}\isafree{sRep}\ \isavar{a}\ {\isacharparenleft}{\kern0pt}\isactrlbold {\isasymlambda}\isavar{c}{\isacharparenright}{\kern0pt}{\isacharparenright}{\kern0pt}{\isacharsemicolon}{\kern0pt}\ {\isasymAnd}\isabound{{\isasymDelta}{\isacharprime}{\kern0pt}}\ \isabound{x}{\isachardot}{\kern0pt}\ {\isasymlbrakk}\isaconst{wfcW}\ \isafree{W}\ \isabound{{\isasymDelta}{\isacharprime}{\kern0pt}}{\isacharsemicolon}{\kern0pt}\ {\isasymAnd}\isabound{{\isasymphi}}{\isachardot}{\kern0pt}\ \isavar{{\isasymDelta}}\ {\isasymturnstile}\ \isabound{{\isasymphi}}\ {\isasymLongrightarrow}\ \isabound{{\isasymDelta}{\isacharprime}{\kern0pt}}\ {\isasymturnstile}\ \isabound{{\isasymphi}}{\isacharsemicolon}{\kern0pt}\ \isabound{{\isasymDelta}{\isacharprime}{\kern0pt}}\ {\isasymturnstile}\ \isafree{sS}\ \isabound{x}{\isacharsemicolon}{\kern0pt}\ \isabound{{\isasymDelta}{\isacharprime}{\kern0pt}}\ {\isasymturnstile}\ \isafree{sMem}\ \isabound{x}\ \isavar{a}{\isacharsemicolon}{\kern0pt}\ \isabound{{\isasymDelta}{\isacharprime}{\kern0pt}}\ {\isasymturnstile}\ \isafree{sEq}\ \isavar{z}\ {\isacharparenleft}{\kern0pt}\isaconst{bsub}\ \isabound{x}\ \isavar{c}{\isacharparenright}{\kern0pt}{\isasymrbrakk}\ {\isasymLongrightarrow}\ \isabound{{\isasymDelta}{\isacharprime}{\kern0pt}}\ {\isasymturnstile}\ \isavar{G}{\isasymrbrakk}\ {\isasymLongrightarrow}\ \isavar{{\isasymDelta}}\ {\isasymturnstile}\ \isavar{G}}%
}%
\SNIP{Hybrids-Paper-Statements:thm:gml-repI-0}{%
\isakeywordONE{thm}\isamarkupfalse%
\ gml{\isacharunderscore}{\kern0pt}repI%
\isanewline%
}%
\SNIP{Hybrids-Paper-Statements:thm:gml-repI-1}{%
\isa{{\isasymlbrakk}\isaconst{wfcW}\ \isafree{W}\ \isavar{{\isasymDelta}}{\isacharsemicolon}{\kern0pt}\ \isavar{{\isasymDelta}}\ {\isasymturnstile}\ \isafree{sS}\ \isavar{a}{\isacharsemicolon}{\kern0pt}\ \isafree{W}\ \isavar{c}{\isacharsemicolon}{\kern0pt}\ {\isasymAnd}\isabound{{\isasymDelta}{\isacharprime}{\kern0pt}}\ \isabound{x}{\isachardot}{\kern0pt}\ {\isasymlbrakk}\isaconst{wfcW}\ \isafree{W}\ \isabound{{\isasymDelta}{\isacharprime}{\kern0pt}}{\isacharsemicolon}{\kern0pt}\ {\isasymAnd}\isabound{{\isasymphi}}{\isachardot}{\kern0pt}\ \isavar{{\isasymDelta}}\ {\isasymturnstile}\ \isabound{{\isasymphi}}\ {\isasymLongrightarrow}\ \isabound{{\isasymDelta}{\isacharprime}{\kern0pt}}\ {\isasymturnstile}\ \isabound{{\isasymphi}}{\isacharsemicolon}{\kern0pt}\ \isabound{{\isasymDelta}{\isacharprime}{\kern0pt}}\ {\isasymturnstile}\ \isafree{sS}\ \isabound{x}{\isacharsemicolon}{\kern0pt}\ \isabound{{\isasymDelta}{\isacharprime}{\kern0pt}}\ {\isasymturnstile}\ \isafree{sMem}\ \isabound{x}\ \isavar{a}{\isasymrbrakk}\ {\isasymLongrightarrow}\ \isabound{{\isasymDelta}{\isacharprime}{\kern0pt}}\ {\isasymturnstile}\ \isafree{sS}\ {\isacharparenleft}{\kern0pt}\isaconst{bsub}\ \isabound{x}\ \isavar{c}{\isacharparenright}{\kern0pt}{\isacharsemicolon}{\kern0pt}\ \isavar{{\isasymDelta}}\ {\isasymturnstile}\ \isafree{sMem}\ \isavar{y}\ \isavar{a}{\isacharsemicolon}{\kern0pt}\ \isavar{{\isasymDelta}}\ {\isasymturnstile}\ \isafree{sS}\ \isavar{y}{\isasymrbrakk}\ {\isasymLongrightarrow}\ \isavar{{\isasymDelta}}\ {\isasymturnstile}\ \isafree{sMem}\ {\isacharparenleft}{\kern0pt}\isaconst{bsub}\ \isavar{y}\ \isavar{c}{\isacharparenright}{\kern0pt}\ {\isacharparenleft}{\kern0pt}\isafree{sRep}\ \isavar{a}\ {\isacharparenleft}{\kern0pt}\isactrlbold {\isasymlambda}\isavar{c}{\isacharparenright}{\kern0pt}{\isacharparenright}{\kern0pt}}%
}%
\SNIP{Hybrids-Paper-Statements:thm:gml-repS-0}{%
\isakeywordONE{thm}\isamarkupfalse%
\ gml{\isacharunderscore}{\kern0pt}repS%
\isanewline%
}%
\SNIP{Hybrids-Paper-Statements:thm:gml-repS-1}{%
\isa{{\isasymlbrakk}\isaconst{wfcW}\ \isafree{W}\ \isavar{{\isasymDelta}}{\isacharsemicolon}{\kern0pt}\ \isavar{{\isasymDelta}}\ {\isasymturnstile}\ \isafree{sS}\ \isavar{a}{\isacharsemicolon}{\kern0pt}\ \isafree{W}\ \isavar{c}{\isacharsemicolon}{\kern0pt}\ {\isasymAnd}\isabound{{\isasymDelta}{\isacharprime}{\kern0pt}}\ \isabound{x}{\isachardot}{\kern0pt}\ {\isasymlbrakk}\isaconst{wfcW}\ \isafree{W}\ \isabound{{\isasymDelta}{\isacharprime}{\kern0pt}}{\isacharsemicolon}{\kern0pt}\ {\isasymAnd}\isabound{{\isasymphi}}{\isachardot}{\kern0pt}\ \isavar{{\isasymDelta}}\ {\isasymturnstile}\ \isabound{{\isasymphi}}\ {\isasymLongrightarrow}\ \isabound{{\isasymDelta}{\isacharprime}{\kern0pt}}\ {\isasymturnstile}\ \isabound{{\isasymphi}}{\isacharsemicolon}{\kern0pt}\ \isabound{{\isasymDelta}{\isacharprime}{\kern0pt}}\ {\isasymturnstile}\ \isafree{sS}\ \isabound{x}{\isacharsemicolon}{\kern0pt}\ \isabound{{\isasymDelta}{\isacharprime}{\kern0pt}}\ {\isasymturnstile}\ \isafree{sMem}\ \isabound{x}\ \isavar{a}{\isasymrbrakk}\ {\isasymLongrightarrow}\ \isabound{{\isasymDelta}{\isacharprime}{\kern0pt}}\ {\isasymturnstile}\ \isafree{sS}\ {\isacharparenleft}{\kern0pt}\isaconst{bsub}\ \isabound{x}\ \isavar{c}{\isacharparenright}{\kern0pt}{\isasymrbrakk}\ {\isasymLongrightarrow}\ \isavar{{\isasymDelta}}\ {\isasymturnstile}\ \isafree{sS}\ {\isacharparenleft}{\kern0pt}\isafree{sRep}\ \isavar{a}\ {\isacharparenleft}{\kern0pt}\isactrlbold {\isasymlambda}\isavar{c}{\isacharparenright}{\kern0pt}{\isacharparenright}{\kern0pt}}%
}%
\SNIP{Hybrids-Paper-Statements:thm:gml-row-S-0}{%
\isakeywordONE{thm}\isamarkupfalse%
\ gml{\isacharunderscore}{\kern0pt}row{\isacharunderscore}{\kern0pt}S%
\isanewline%
}%
\SNIP{Hybrids-Paper-Statements:thm:gml-row-S-1}{%
\isa{{\isasymlbrakk}\isaconst{wfcW}\ \isafree{W}\ \isavar{{\isasymDelta}}{\isacharsemicolon}{\kern0pt}\ \isavar{{\isasymDelta}}\ {\isasymturnstile}\ \isafree{sS}\ \isavar{b}{\isacharsemicolon}{\kern0pt}\ \isavar{{\isasymDelta}}\ {\isasymturnstile}\ \isafree{sS}\ \isavar{x}{\isasymrbrakk}\ {\isasymLongrightarrow}\ \isavar{{\isasymDelta}}\ {\isasymturnstile}\ \isafree{sS}\ {\isacharparenleft}{\kern0pt}\isaconst{gml{\isacharunderscore}{\kern0pt}row}\ \isavar{b}\ \isavar{x}{\isacharparenright}{\kern0pt}}%
}%
\SNIP{Hybrids-Paper-Statements:thm:gml-sepD-0}{%
\isakeywordONE{thm}\isamarkupfalse%
\ gml{\isacharunderscore}{\kern0pt}sepD%
\isanewline%
}%
\SNIP{Hybrids-Paper-Statements:thm:gml-sepD-1}{%
\isa{{\isasymlbrakk}\isaconst{wfcW}\ \isafree{W}\ \isavar{{\isasymDelta}}{\isacharsemicolon}{\kern0pt}\ \isavar{{\isasymDelta}}\ {\isasymturnstile}\ \isafree{sS}\ \isavar{a}{\isacharsemicolon}{\kern0pt}\ \isafree{W}\ \isavar{c}{\isacharsemicolon}{\kern0pt}\ {\isasymAnd}\isabound{{\isasymDelta}{\isacharprime}{\kern0pt}}\ \isabound{x}{\isachardot}{\kern0pt}\ {\isasymlbrakk}\isaconst{wfcW}\ \isafree{W}\ \isabound{{\isasymDelta}{\isacharprime}{\kern0pt}}{\isacharsemicolon}{\kern0pt}\ {\isasymAnd}\isabound{{\isasymphi}}{\isachardot}{\kern0pt}\ \isavar{{\isasymDelta}}\ {\isasymturnstile}\ \isabound{{\isasymphi}}\ {\isasymLongrightarrow}\ \isabound{{\isasymDelta}{\isacharprime}{\kern0pt}}\ {\isasymturnstile}\ \isabound{{\isasymphi}}{\isacharsemicolon}{\kern0pt}\ \isabound{{\isasymDelta}{\isacharprime}{\kern0pt}}\ {\isasymturnstile}\ \isafree{sS}\ \isabound{x}{\isacharsemicolon}{\kern0pt}\ \isabound{{\isasymDelta}{\isacharprime}{\kern0pt}}\ {\isasymturnstile}\ \isafree{sMem}\ \isabound{x}\ \isavar{a}{\isasymrbrakk}\ {\isasymLongrightarrow}\ \isabound{{\isasymDelta}{\isacharprime}{\kern0pt}}\ {\isasymturnstile}\ \isaconst{bsub}\ \isabound{x}\ \isavar{c}\ \isactrlbold B{\isacharsemicolon}{\kern0pt}\ \isavar{{\isasymDelta}}\ {\isasymturnstile}\ \isafree{sMem}\ \isavar{y}\ {\isacharparenleft}{\kern0pt}\isafree{sSep}\ \isavar{a}\ {\isacharparenleft}{\kern0pt}\isactrlbold {\isasymlambda}\isavar{c}{\isacharparenright}{\kern0pt}{\isacharparenright}{\kern0pt}{\isacharsemicolon}{\kern0pt}\ \isavar{{\isasymDelta}}\ {\isasymturnstile}\ \isafree{sS}\ \isavar{y}{\isasymrbrakk}\ {\isasymLongrightarrow}\ \isavar{{\isasymDelta}}\ {\isasymturnstile}\ \isafree{sMem}\ \isavar{y}\ \isavar{a}\isasep\isanewline%
}%
\SNIP{Hybrids-Paper-Statements:thm:gml-sepD-2}{%
{\isasymlbrakk}\isaconst{wfcW}\ \isafree{W}\ \isavar{{\isasymDelta}}{\isacharsemicolon}{\kern0pt}\ \isavar{{\isasymDelta}}\ {\isasymturnstile}\ \isafree{sS}\ \isavar{a}{\isacharsemicolon}{\kern0pt}\ \isafree{W}\ \isavar{c}{\isacharsemicolon}{\kern0pt}\ {\isasymAnd}\isabound{{\isasymDelta}{\isacharprime}{\kern0pt}}\ \isabound{x}{\isachardot}{\kern0pt}\ {\isasymlbrakk}\isaconst{wfcW}\ \isafree{W}\ \isabound{{\isasymDelta}{\isacharprime}{\kern0pt}}{\isacharsemicolon}{\kern0pt}\ {\isasymAnd}\isabound{{\isasymphi}}{\isachardot}{\kern0pt}\ \isavar{{\isasymDelta}}\ {\isasymturnstile}\ \isabound{{\isasymphi}}\ {\isasymLongrightarrow}\ \isabound{{\isasymDelta}{\isacharprime}{\kern0pt}}\ {\isasymturnstile}\ \isabound{{\isasymphi}}{\isacharsemicolon}{\kern0pt}\ \isabound{{\isasymDelta}{\isacharprime}{\kern0pt}}\ {\isasymturnstile}\ \isafree{sS}\ \isabound{x}{\isacharsemicolon}{\kern0pt}\ \isabound{{\isasymDelta}{\isacharprime}{\kern0pt}}\ {\isasymturnstile}\ \isafree{sMem}\ \isabound{x}\ \isavar{a}{\isasymrbrakk}\ {\isasymLongrightarrow}\ \isabound{{\isasymDelta}{\isacharprime}{\kern0pt}}\ {\isasymturnstile}\ \isaconst{bsub}\ \isabound{x}\ \isavar{c}\ \isactrlbold B{\isacharsemicolon}{\kern0pt}\ \isavar{{\isasymDelta}}\ {\isasymturnstile}\ \isafree{sMem}\ \isavar{y}\ {\isacharparenleft}{\kern0pt}\isafree{sSep}\ \isavar{a}\ {\isacharparenleft}{\kern0pt}\isactrlbold {\isasymlambda}\isavar{c}{\isacharparenright}{\kern0pt}{\isacharparenright}{\kern0pt}{\isacharsemicolon}{\kern0pt}\ \isavar{{\isasymDelta}}\ {\isasymturnstile}\ \isafree{sS}\ \isavar{y}{\isasymrbrakk}\ {\isasymLongrightarrow}\ \isavar{{\isasymDelta}}\ {\isasymturnstile}\ \isaconst{bsub}\ \isavar{y}\ \isavar{c}}%
}%
\SNIP{Hybrids-Paper-Statements:thm:gml-sepI-0}{%
\isakeywordONE{thm}\isamarkupfalse%
\ gml{\isacharunderscore}{\kern0pt}sepI%
\isanewline%
}%
\SNIP{Hybrids-Paper-Statements:thm:gml-sepI-1}{%
\isa{{\isasymlbrakk}\isaconst{wfcW}\ \isafree{W}\ \isavar{{\isasymDelta}}{\isacharsemicolon}{\kern0pt}\ \isavar{{\isasymDelta}}\ {\isasymturnstile}\ \isafree{sS}\ \isavar{a}{\isacharsemicolon}{\kern0pt}\ \isafree{W}\ \isavar{c}{\isacharsemicolon}{\kern0pt}\ {\isasymAnd}\isabound{{\isasymDelta}{\isacharprime}{\kern0pt}}\ \isabound{x}{\isachardot}{\kern0pt}\ {\isasymlbrakk}\isaconst{wfcW}\ \isafree{W}\ \isabound{{\isasymDelta}{\isacharprime}{\kern0pt}}{\isacharsemicolon}{\kern0pt}\ {\isasymAnd}\isabound{{\isasymphi}}{\isachardot}{\kern0pt}\ \isavar{{\isasymDelta}}\ {\isasymturnstile}\ \isabound{{\isasymphi}}\ {\isasymLongrightarrow}\ \isabound{{\isasymDelta}{\isacharprime}{\kern0pt}}\ {\isasymturnstile}\ \isabound{{\isasymphi}}{\isacharsemicolon}{\kern0pt}\ \isabound{{\isasymDelta}{\isacharprime}{\kern0pt}}\ {\isasymturnstile}\ \isafree{sS}\ \isabound{x}{\isacharsemicolon}{\kern0pt}\ \isabound{{\isasymDelta}{\isacharprime}{\kern0pt}}\ {\isasymturnstile}\ \isafree{sMem}\ \isabound{x}\ \isavar{a}{\isasymrbrakk}\ {\isasymLongrightarrow}\ \isabound{{\isasymDelta}{\isacharprime}{\kern0pt}}\ {\isasymturnstile}\ \isaconst{bsub}\ \isabound{x}\ \isavar{c}\ \isactrlbold B{\isacharsemicolon}{\kern0pt}\ \isavar{{\isasymDelta}}\ {\isasymturnstile}\ \isafree{sMem}\ \isavar{y}\ \isavar{a}{\isacharsemicolon}{\kern0pt}\ \isavar{{\isasymDelta}}\ {\isasymturnstile}\ \isafree{sS}\ \isavar{y}{\isacharsemicolon}{\kern0pt}\ \isavar{{\isasymDelta}}\ {\isasymturnstile}\ \isaconst{bsub}\ \isavar{y}\ \isavar{c}{\isasymrbrakk}\ {\isasymLongrightarrow}\ \isavar{{\isasymDelta}}\ {\isasymturnstile}\ \isafree{sMem}\ \isavar{y}\ {\isacharparenleft}{\kern0pt}\isafree{sSep}\ \isavar{a}\ {\isacharparenleft}{\kern0pt}\isactrlbold {\isasymlambda}\isavar{c}{\isacharparenright}{\kern0pt}{\isacharparenright}{\kern0pt}}%
}%
\SNIP{Hybrids-Paper-Statements:thm:gml-sepS-0}{%
\isakeywordONE{thm}\isamarkupfalse%
\ gml{\isacharunderscore}{\kern0pt}sepS%
\isanewline%
}%
\SNIP{Hybrids-Paper-Statements:thm:gml-sepS-1}{%
\isa{{\isasymlbrakk}\isaconst{wfcW}\ \isafree{W}\ \isavar{{\isasymDelta}}{\isacharsemicolon}{\kern0pt}\ \isavar{{\isasymDelta}}\ {\isasymturnstile}\ \isafree{sS}\ \isavar{a}{\isacharsemicolon}{\kern0pt}\ \isafree{W}\ \isavar{c}{\isacharsemicolon}{\kern0pt}\ {\isasymAnd}\isabound{{\isasymDelta}{\isacharprime}{\kern0pt}}\ \isabound{x}{\isachardot}{\kern0pt}\ {\isasymlbrakk}\isaconst{wfcW}\ \isafree{W}\ \isabound{{\isasymDelta}{\isacharprime}{\kern0pt}}{\isacharsemicolon}{\kern0pt}\ {\isasymAnd}\isabound{{\isasymphi}}{\isachardot}{\kern0pt}\ \isavar{{\isasymDelta}}\ {\isasymturnstile}\ \isabound{{\isasymphi}}\ {\isasymLongrightarrow}\ \isabound{{\isasymDelta}{\isacharprime}{\kern0pt}}\ {\isasymturnstile}\ \isabound{{\isasymphi}}{\isacharsemicolon}{\kern0pt}\ \isabound{{\isasymDelta}{\isacharprime}{\kern0pt}}\ {\isasymturnstile}\ \isafree{sS}\ \isabound{x}{\isacharsemicolon}{\kern0pt}\ \isabound{{\isasymDelta}{\isacharprime}{\kern0pt}}\ {\isasymturnstile}\ \isafree{sMem}\ \isabound{x}\ \isavar{a}{\isasymrbrakk}\ {\isasymLongrightarrow}\ \isabound{{\isasymDelta}{\isacharprime}{\kern0pt}}\ {\isasymturnstile}\ \isaconst{bsub}\ \isabound{x}\ \isavar{c}\ \isactrlbold B{\isasymrbrakk}\ {\isasymLongrightarrow}\ \isavar{{\isasymDelta}}\ {\isasymturnstile}\ \isafree{sS}\ {\isacharparenleft}{\kern0pt}\isafree{sSep}\ \isavar{a}\ {\isacharparenleft}{\kern0pt}\isactrlbold {\isasymlambda}\isavar{c}{\isacharparenright}{\kern0pt}{\isacharparenright}{\kern0pt}}%
}%
\SNIP{Hybrids-Paper-Statements:thm:gml-sig-S-0}{%
\isakeywordONE{thm}\isamarkupfalse%
\ gml{\isacharunderscore}{\kern0pt}sig{\isacharunderscore}{\kern0pt}S%
\isanewline%
}%
\SNIP{Hybrids-Paper-Statements:thm:gml-sig-S-1}{%
\isa{{\isasymlbrakk}\isaconst{wfcW}\ \isafree{W}\ \isavar{{\isasymDelta}}{\isacharsemicolon}{\kern0pt}\ \isavar{{\isasymDelta}}\ {\isasymturnstile}\ \isafree{sS}\ \isavar{a}{\isacharsemicolon}{\kern0pt}\ \isafree{W}\ \isavar{b}{\isacharsemicolon}{\kern0pt}\ {\isasymAnd}\isabound{{\isasymDelta}{\isacharprime}{\kern0pt}}\ \isabound{x}{\isachardot}{\kern0pt}\ {\isasymlbrakk}\isaconst{wfcW}\ \isafree{W}\ \isabound{{\isasymDelta}{\isacharprime}{\kern0pt}}{\isacharsemicolon}{\kern0pt}\ {\isasymAnd}\isabound{{\isasymphi}}{\isachardot}{\kern0pt}\ \isavar{{\isasymDelta}}\ {\isasymturnstile}\ \isabound{{\isasymphi}}\ {\isasymLongrightarrow}\ \isabound{{\isasymDelta}{\isacharprime}{\kern0pt}}\ {\isasymturnstile}\ \isabound{{\isasymphi}}{\isacharsemicolon}{\kern0pt}\ \isabound{{\isasymDelta}{\isacharprime}{\kern0pt}}\ {\isasymturnstile}\ \isafree{sS}\ \isabound{x}{\isacharsemicolon}{\kern0pt}\ \isabound{{\isasymDelta}{\isacharprime}{\kern0pt}}\ {\isasymturnstile}\ \isafree{sMem}\ \isabound{x}\ \isavar{a}{\isasymrbrakk}\ {\isasymLongrightarrow}\ \isabound{{\isasymDelta}{\isacharprime}{\kern0pt}}\ {\isasymturnstile}\ \isafree{sS}\ {\isacharparenleft}{\kern0pt}\isaconst{bsub}\ \isabound{x}\ \isavar{b}{\isacharparenright}{\kern0pt}{\isasymrbrakk}\ {\isasymLongrightarrow}\ \isavar{{\isasymDelta}}\ {\isasymturnstile}\ \isafree{sS}\ {\isacharparenleft}{\kern0pt}\isaconst{gml{\isacharunderscore}{\kern0pt}sig}\ \isavar{a}\ \isavar{b}{\isacharparenright}{\kern0pt}}%
}%
\SNIP{Hybrids-Paper-Statements:thm:gml-sig-memE-0}{%
\isakeywordONE{thm}\isamarkupfalse%
\ gml{\isacharunderscore}{\kern0pt}sig{\isacharunderscore}{\kern0pt}memE%
\isanewline%
}%
\SNIP{Hybrids-Paper-Statements:thm:gml-sig-memE-1}{%
\isa{{\isasymlbrakk}\isaconst{wfcW}\ \isafree{W}\ \isavar{{\isasymDelta}}{\isacharsemicolon}{\kern0pt}\ \isavar{{\isasymDelta}}\ {\isasymturnstile}\ \isafree{sS}\ \isavar{a}{\isacharsemicolon}{\kern0pt}\ \isafree{W}\ \isavar{b}{\isacharsemicolon}{\kern0pt}\ {\isasymAnd}\isabound{{\isasymDelta}{\isacharprime}{\kern0pt}}\ \isabound{x}{\isachardot}{\kern0pt}\ {\isasymlbrakk}\isaconst{wfcW}\ \isafree{W}\ \isabound{{\isasymDelta}{\isacharprime}{\kern0pt}}{\isacharsemicolon}{\kern0pt}\ {\isasymAnd}\isabound{{\isasymphi}}{\isachardot}{\kern0pt}\ \isavar{{\isasymDelta}}\ {\isasymturnstile}\ \isabound{{\isasymphi}}\ {\isasymLongrightarrow}\ \isabound{{\isasymDelta}{\isacharprime}{\kern0pt}}\ {\isasymturnstile}\ \isabound{{\isasymphi}}{\isacharsemicolon}{\kern0pt}\ \isabound{{\isasymDelta}{\isacharprime}{\kern0pt}}\ {\isasymturnstile}\ \isafree{sS}\ \isabound{x}{\isacharsemicolon}{\kern0pt}\ \isabound{{\isasymDelta}{\isacharprime}{\kern0pt}}\ {\isasymturnstile}\ \isafree{sMem}\ \isabound{x}\ \isavar{a}{\isasymrbrakk}\ {\isasymLongrightarrow}\ \isabound{{\isasymDelta}{\isacharprime}{\kern0pt}}\ {\isasymturnstile}\ \isafree{sS}\ {\isacharparenleft}{\kern0pt}\isaconst{bsub}\ \isabound{x}\ \isavar{b}{\isacharparenright}{\kern0pt}{\isacharsemicolon}{\kern0pt}\ \isavar{{\isasymDelta}}\ {\isasymturnstile}\ \isafree{sMem}\ \isavar{p}\ {\isacharparenleft}{\kern0pt}\isaconst{gml{\isacharunderscore}{\kern0pt}sig}\ \isavar{a}\ \isavar{b}{\isacharparenright}{\kern0pt}{\isacharsemicolon}{\kern0pt}\ {\isasymAnd}\isabound{{\isasymDelta}{\isacharprime}{\kern0pt}}\ \isabound{x}\ \isabound{y}{\isachardot}{\kern0pt}\ {\isasymlbrakk}\isaconst{wfcW}\ \isafree{W}\ \isabound{{\isasymDelta}{\isacharprime}{\kern0pt}}{\isacharsemicolon}{\kern0pt}\ {\isasymAnd}\isabound{{\isasymphi}}{\isachardot}{\kern0pt}\ \isavar{{\isasymDelta}}\ {\isasymturnstile}\ \isabound{{\isasymphi}}\ {\isasymLongrightarrow}\ \isabound{{\isasymDelta}{\isacharprime}{\kern0pt}}\ {\isasymturnstile}\ \isabound{{\isasymphi}}{\isacharsemicolon}{\kern0pt}\ \isabound{{\isasymDelta}{\isacharprime}{\kern0pt}}\ {\isasymturnstile}\ \isafree{sS}\ \isabound{x}{\isacharsemicolon}{\kern0pt}\ \isabound{{\isasymDelta}{\isacharprime}{\kern0pt}}\ {\isasymturnstile}\ \isafree{sMem}\ \isabound{x}\ \isavar{a}{\isacharsemicolon}{\kern0pt}\ \isabound{{\isasymDelta}{\isacharprime}{\kern0pt}}\ {\isasymturnstile}\ \isafree{sS}\ \isabound{y}{\isacharsemicolon}{\kern0pt}\ \isabound{{\isasymDelta}{\isacharprime}{\kern0pt}}\ {\isasymturnstile}\ \isafree{sMem}\ \isabound{y}\ {\isacharparenleft}{\kern0pt}\isaconst{bsub}\ \isabound{x}\ \isavar{b}{\isacharparenright}{\kern0pt}{\isacharsemicolon}{\kern0pt}\ \isabound{{\isasymDelta}{\isacharprime}{\kern0pt}}\ {\isasymturnstile}\ \isafree{sEq}\ \isavar{p}\ {\isacharparenleft}{\kern0pt}\isaconst{gml{\isacharunderscore}{\kern0pt}kp}\ \isabound{x}\ \isabound{y}{\isacharparenright}{\kern0pt}{\isasymrbrakk}\ {\isasymLongrightarrow}\ \isabound{{\isasymDelta}{\isacharprime}{\kern0pt}}\ {\isasymturnstile}\ \isavar{G}{\isasymrbrakk}\ {\isasymLongrightarrow}\ \isavar{{\isasymDelta}}\ {\isasymturnstile}\ \isavar{G}}%
}%
\SNIP{Hybrids-Paper-Statements:thm:gml-sig-memI-0}{%
\isakeywordONE{thm}\isamarkupfalse%
\ gml{\isacharunderscore}{\kern0pt}sig{\isacharunderscore}{\kern0pt}memI%
\isanewline%
}%
\SNIP{Hybrids-Paper-Statements:thm:gml-sig-memI-1}{%
\isa{{\isasymlbrakk}\isaconst{wfcW}\ \isafree{W}\ \isavar{{\isasymDelta}}{\isacharsemicolon}{\kern0pt}\ \isavar{{\isasymDelta}}\ {\isasymturnstile}\ \isafree{sS}\ \isavar{a}{\isacharsemicolon}{\kern0pt}\ \isafree{W}\ \isavar{b}{\isacharsemicolon}{\kern0pt}\ {\isasymAnd}\isabound{{\isasymDelta}{\isacharprime}{\kern0pt}}\ \isabound{x}{\isachardot}{\kern0pt}\ {\isasymlbrakk}\isaconst{wfcW}\ \isafree{W}\ \isabound{{\isasymDelta}{\isacharprime}{\kern0pt}}{\isacharsemicolon}{\kern0pt}\ {\isasymAnd}\isabound{{\isasymphi}}{\isachardot}{\kern0pt}\ \isavar{{\isasymDelta}}\ {\isasymturnstile}\ \isabound{{\isasymphi}}\ {\isasymLongrightarrow}\ \isabound{{\isasymDelta}{\isacharprime}{\kern0pt}}\ {\isasymturnstile}\ \isabound{{\isasymphi}}{\isacharsemicolon}{\kern0pt}\ \isabound{{\isasymDelta}{\isacharprime}{\kern0pt}}\ {\isasymturnstile}\ \isafree{sS}\ \isabound{x}{\isacharsemicolon}{\kern0pt}\ \isabound{{\isasymDelta}{\isacharprime}{\kern0pt}}\ {\isasymturnstile}\ \isafree{sMem}\ \isabound{x}\ \isavar{a}{\isasymrbrakk}\ {\isasymLongrightarrow}\ \isabound{{\isasymDelta}{\isacharprime}{\kern0pt}}\ {\isasymturnstile}\ \isafree{sS}\ {\isacharparenleft}{\kern0pt}\isaconst{bsub}\ \isabound{x}\ \isavar{b}{\isacharparenright}{\kern0pt}{\isacharsemicolon}{\kern0pt}\ \isavar{{\isasymDelta}}\ {\isasymturnstile}\ \isafree{sMem}\ \isavar{x}\ \isavar{a}{\isacharsemicolon}{\kern0pt}\ \isavar{{\isasymDelta}}\ {\isasymturnstile}\ \isafree{sS}\ \isavar{x}{\isacharsemicolon}{\kern0pt}\ \isavar{{\isasymDelta}}\ {\isasymturnstile}\ \isafree{sMem}\ \isavar{y}\ {\isacharparenleft}{\kern0pt}\isaconst{bsub}\ \isavar{x}\ \isavar{b}{\isacharparenright}{\kern0pt}{\isasymrbrakk}\ {\isasymLongrightarrow}\ \isavar{{\isasymDelta}}\ {\isasymturnstile}\ \isafree{sMem}\ {\isacharparenleft}{\kern0pt}\isaconst{gml{\isacharunderscore}{\kern0pt}kp}\ \isavar{x}\ \isavar{y}{\isacharparenright}{\kern0pt}\ {\isacharparenleft}{\kern0pt}\isaconst{gml{\isacharunderscore}{\kern0pt}sig}\ \isavar{a}\ \isavar{b}{\isacharparenright}{\kern0pt}}%
}%
\SNIP{Hybrids-Paper-Statements:thm:gml-sng-0}{%
\isakeywordONE{thm}\isamarkupfalse%
\ gml{\isacharunderscore}{\kern0pt}sng%
\isanewline%
}%
\SNIP{Hybrids-Paper-Statements:thm:gml-sng-1}{%
\isa{{\isasymlbrakk}\isaconst{wfcW}\ \isafree{W}\ \isavar{{\isasymDelta}}{\isacharsemicolon}{\kern0pt}\ \isavar{{\isasymDelta}}\ {\isasymturnstile}\ \isafree{sEq}\ {\isacharparenleft}{\kern0pt}\isafree{sPair}\ \isavar{x}\ \isavar{x}{\isacharparenright}{\kern0pt}\ {\isacharparenleft}{\kern0pt}\isafree{sPair}\ \isavar{u}\ \isavar{v}{\isacharparenright}{\kern0pt}{\isacharsemicolon}{\kern0pt}\ \isavar{{\isasymDelta}}\ {\isasymturnstile}\ \isafree{sS}\ \isavar{x}{\isacharsemicolon}{\kern0pt}\ \isavar{{\isasymDelta}}\ {\isasymturnstile}\ \isafree{sS}\ \isavar{u}{\isacharsemicolon}{\kern0pt}\ \isavar{{\isasymDelta}}\ {\isasymturnstile}\ \isafree{sS}\ \isavar{v}{\isasymrbrakk}\ {\isasymLongrightarrow}\ \isavar{{\isasymDelta}}\ {\isasymturnstile}\ \isafree{sEq}\ \isavar{u}\ \isavar{x}\isasep\isanewline%
}%
\SNIP{Hybrids-Paper-Statements:thm:gml-sng-2}{%
{\isasymlbrakk}\isaconst{wfcW}\ \isafree{W}\ \isavar{{\isasymDelta}}{\isacharsemicolon}{\kern0pt}\ \isavar{{\isasymDelta}}\ {\isasymturnstile}\ \isafree{sEq}\ {\isacharparenleft}{\kern0pt}\isafree{sPair}\ \isavar{x}\ \isavar{x}{\isacharparenright}{\kern0pt}\ {\isacharparenleft}{\kern0pt}\isafree{sPair}\ \isavar{u}\ \isavar{v}{\isacharparenright}{\kern0pt}{\isacharsemicolon}{\kern0pt}\ \isavar{{\isasymDelta}}\ {\isasymturnstile}\ \isafree{sS}\ \isavar{x}{\isacharsemicolon}{\kern0pt}\ \isavar{{\isasymDelta}}\ {\isasymturnstile}\ \isafree{sS}\ \isavar{u}{\isacharsemicolon}{\kern0pt}\ \isavar{{\isasymDelta}}\ {\isasymturnstile}\ \isafree{sS}\ \isavar{v}{\isasymrbrakk}\ {\isasymLongrightarrow}\ \isavar{{\isasymDelta}}\ {\isasymturnstile}\ \isafree{sEq}\ \isavar{v}\ \isavar{x}}%
}%
\SNIP{Hybrids-Paper-Statements:thm:gml-split-beta-0}{%
\isakeywordONE{thm}\isamarkupfalse%
\ gml{\isacharunderscore}{\kern0pt}split{\isacharunderscore}{\kern0pt}beta%
\isanewline%
}%
\SNIP{Hybrids-Paper-Statements:thm:gml-split-beta-1}{%
\isa{{\isasymlbrakk}\isaconst{wfcW}\ \isafree{W}\ \isavar{{\isasymDelta}}{\isacharsemicolon}{\kern0pt}\ \isavar{{\isasymDelta}}\ {\isasymturnstile}\ \isafree{sS}\ \isavar{a}{\isacharsemicolon}{\kern0pt}\ \isafree{W}\ \isavar{b}{\isacharsemicolon}{\kern0pt}\ {\isasymAnd}\isabound{{\isasymDelta}{\isacharprime}{\kern0pt}}\ \isabound{x}{\isachardot}{\kern0pt}\ {\isasymlbrakk}\isaconst{wfcW}\ \isafree{W}\ \isabound{{\isasymDelta}{\isacharprime}{\kern0pt}}{\isacharsemicolon}{\kern0pt}\ {\isasymAnd}\isabound{{\isasymphi}}{\isachardot}{\kern0pt}\ \isavar{{\isasymDelta}}\ {\isasymturnstile}\ \isabound{{\isasymphi}}\ {\isasymLongrightarrow}\ \isabound{{\isasymDelta}{\isacharprime}{\kern0pt}}\ {\isasymturnstile}\ \isabound{{\isasymphi}}{\isacharsemicolon}{\kern0pt}\ \isabound{{\isasymDelta}{\isacharprime}{\kern0pt}}\ {\isasymturnstile}\ \isafree{sS}\ \isabound{x}{\isacharsemicolon}{\kern0pt}\ \isabound{{\isasymDelta}{\isacharprime}{\kern0pt}}\ {\isasymturnstile}\ \isafree{sMem}\ \isabound{x}\ \isavar{a}{\isasymrbrakk}\ {\isasymLongrightarrow}\ \isabound{{\isasymDelta}{\isacharprime}{\kern0pt}}\ {\isasymturnstile}\ \isafree{sS}\ {\isacharparenleft}{\kern0pt}\isaconst{bsub}\ \isabound{x}\ \isavar{b}{\isacharparenright}{\kern0pt}{\isacharsemicolon}{\kern0pt}\ \isafree{W}\ \isavar{C}{\isacharsemicolon}{\kern0pt}\ {\isasymAnd}\isabound{{\isasymDelta}{\isacharprime}{\kern0pt}}\ \isabound{z}{\isachardot}{\kern0pt}\ {\isasymlbrakk}\isaconst{wfcW}\ \isafree{W}\ \isabound{{\isasymDelta}{\isacharprime}{\kern0pt}}{\isacharsemicolon}{\kern0pt}\ {\isasymAnd}\isabound{{\isasymphi}}{\isachardot}{\kern0pt}\ \isavar{{\isasymDelta}}\ {\isasymturnstile}\ \isabound{{\isasymphi}}\ {\isasymLongrightarrow}\ \isabound{{\isasymDelta}{\isacharprime}{\kern0pt}}\ {\isasymturnstile}\ \isabound{{\isasymphi}}{\isacharsemicolon}{\kern0pt}\ \isabound{{\isasymDelta}{\isacharprime}{\kern0pt}}\ {\isasymturnstile}\ \isafree{sS}\ \isabound{z}{\isacharsemicolon}{\kern0pt}\ \isabound{{\isasymDelta}{\isacharprime}{\kern0pt}}\ {\isasymturnstile}\ \isafree{sMem}\ \isabound{z}\ {\isacharparenleft}{\kern0pt}\isaconst{gml{\isacharunderscore}{\kern0pt}sig}\ \isavar{a}\ \isavar{b}{\isacharparenright}{\kern0pt}{\isasymrbrakk}\ {\isasymLongrightarrow}\ \isabound{{\isasymDelta}{\isacharprime}{\kern0pt}}\ {\isasymturnstile}\ \isafree{sS}\ {\isacharparenleft}{\kern0pt}\isaconst{bsub}\ \isabound{z}\ \isavar{C}{\isacharparenright}{\kern0pt}{\isacharsemicolon}{\kern0pt}\ \isafree{W}\ \isavar{d}{\isacharsemicolon}{\kern0pt}\ {\isasymAnd}\isabound{{\isasymDelta}{\isacharprime}{\kern0pt}}\ \isabound{x}\ \isabound{y}{\isachardot}{\kern0pt}\ {\isasymlbrakk}\isaconst{wfcW}\ \isafree{W}\ \isabound{{\isasymDelta}{\isacharprime}{\kern0pt}}{\isacharsemicolon}{\kern0pt}\ {\isasymAnd}\isabound{{\isasymphi}}{\isachardot}{\kern0pt}\ \isavar{{\isasymDelta}}\ {\isasymturnstile}\ \isabound{{\isasymphi}}\ {\isasymLongrightarrow}\ \isabound{{\isasymDelta}{\isacharprime}{\kern0pt}}\ {\isasymturnstile}\ \isabound{{\isasymphi}}{\isacharsemicolon}{\kern0pt}\ \isabound{{\isasymDelta}{\isacharprime}{\kern0pt}}\ {\isasymturnstile}\ \isafree{sS}\ \isabound{x}{\isacharsemicolon}{\kern0pt}\ \isabound{{\isasymDelta}{\isacharprime}{\kern0pt}}\ {\isasymturnstile}\ \isafree{sMem}\ \isabound{x}\ \isavar{a}{\isacharsemicolon}{\kern0pt}\ \isabound{{\isasymDelta}{\isacharprime}{\kern0pt}}\ {\isasymturnstile}\ \isafree{sS}\ \isabound{y}{\isacharsemicolon}{\kern0pt}\ \isabound{{\isasymDelta}{\isacharprime}{\kern0pt}}\ {\isasymturnstile}\ \isafree{sMem}\ \isabound{y}\ {\isacharparenleft}{\kern0pt}\isaconst{bsub}\ \isabound{x}\ \isavar{b}{\isacharparenright}{\kern0pt}{\isasymrbrakk}\ {\isasymLongrightarrow}\ \isabound{{\isasymDelta}{\isacharprime}{\kern0pt}}\ {\isasymturnstile}\ \isafree{sMem}\ {\isacharparenleft}{\kern0pt}\isaconst{gml{\isacharunderscore}{\kern0pt}s{\isadigit{2}}}\ \isavar{d}\ \isabound{x}\ \isabound{y}{\isacharparenright}{\kern0pt}\ {\isacharparenleft}{\kern0pt}\isaconst{bsub}\ {\isacharparenleft}{\kern0pt}\isaconst{gml{\isacharunderscore}{\kern0pt}kp}\ \isabound{x}\ \isabound{y}{\isacharparenright}{\kern0pt}\ \isavar{C}{\isacharparenright}{\kern0pt}{\isacharsemicolon}{\kern0pt}\ \isavar{{\isasymDelta}}\ {\isasymturnstile}\ \isafree{sS}\ \isavar{x}{\isacharsemicolon}{\kern0pt}\ \isavar{{\isasymDelta}}\ {\isasymturnstile}\ \isafree{sMem}\ \isavar{x}\ \isavar{a}{\isacharsemicolon}{\kern0pt}\ \isavar{{\isasymDelta}}\ {\isasymturnstile}\ \isafree{sS}\ \isavar{y}{\isacharsemicolon}{\kern0pt}\ \isavar{{\isasymDelta}}\ {\isasymturnstile}\ \isafree{sMem}\ \isavar{y}\ {\isacharparenleft}{\kern0pt}\isaconst{bsub}\ \isavar{x}\ \isavar{b}{\isacharparenright}{\kern0pt}{\isasymrbrakk}\ {\isasymLongrightarrow}\ \isavar{{\isasymDelta}}\ {\isasymturnstile}\ \isafree{sEq}\ {\isacharparenleft}{\kern0pt}\isaconst{gml{\isacharunderscore}{\kern0pt}split}\ \isavar{d}\ {\isacharparenleft}{\kern0pt}\isaconst{gml{\isacharunderscore}{\kern0pt}kp}\ \isavar{x}\ \isavar{y}{\isacharparenright}{\kern0pt}{\isacharparenright}{\kern0pt}\ {\isacharparenleft}{\kern0pt}\isaconst{gml{\isacharunderscore}{\kern0pt}s{\isadigit{2}}}\ \isavar{d}\ \isavar{x}\ \isavar{y}{\isacharparenright}{\kern0pt}}%
}%
\SNIP{Hybrids-Paper-Statements:thm:gml-split-mem-0}{%
\isakeywordONE{thm}\isamarkupfalse%
\ gml{\isacharunderscore}{\kern0pt}split{\isacharunderscore}{\kern0pt}mem%
\isanewline%
}%
\SNIP{Hybrids-Paper-Statements:thm:gml-split-mem-1}{%
\isa{{\isasymlbrakk}\isaconst{wfcW}\ \isafree{W}\ \isavar{{\isasymDelta}}{\isacharsemicolon}{\kern0pt}\ \isavar{{\isasymDelta}}\ {\isasymturnstile}\ \isafree{sS}\ \isavar{a}{\isacharsemicolon}{\kern0pt}\ \isafree{W}\ \isavar{b}{\isacharsemicolon}{\kern0pt}\ {\isasymAnd}\isabound{{\isasymDelta}{\isacharprime}{\kern0pt}}\ \isabound{x}{\isachardot}{\kern0pt}\ {\isasymlbrakk}\isaconst{wfcW}\ \isafree{W}\ \isabound{{\isasymDelta}{\isacharprime}{\kern0pt}}{\isacharsemicolon}{\kern0pt}\ {\isasymAnd}\isabound{{\isasymphi}}{\isachardot}{\kern0pt}\ \isavar{{\isasymDelta}}\ {\isasymturnstile}\ \isabound{{\isasymphi}}\ {\isasymLongrightarrow}\ \isabound{{\isasymDelta}{\isacharprime}{\kern0pt}}\ {\isasymturnstile}\ \isabound{{\isasymphi}}{\isacharsemicolon}{\kern0pt}\ \isabound{{\isasymDelta}{\isacharprime}{\kern0pt}}\ {\isasymturnstile}\ \isafree{sS}\ \isabound{x}{\isacharsemicolon}{\kern0pt}\ \isabound{{\isasymDelta}{\isacharprime}{\kern0pt}}\ {\isasymturnstile}\ \isafree{sMem}\ \isabound{x}\ \isavar{a}{\isasymrbrakk}\ {\isasymLongrightarrow}\ \isabound{{\isasymDelta}{\isacharprime}{\kern0pt}}\ {\isasymturnstile}\ \isafree{sS}\ {\isacharparenleft}{\kern0pt}\isaconst{bsub}\ \isabound{x}\ \isavar{b}{\isacharparenright}{\kern0pt}{\isacharsemicolon}{\kern0pt}\ \isafree{W}\ \isavar{C}{\isacharsemicolon}{\kern0pt}\ {\isasymAnd}\isabound{{\isasymDelta}{\isacharprime}{\kern0pt}}\ \isabound{z}{\isachardot}{\kern0pt}\ {\isasymlbrakk}\isaconst{wfcW}\ \isafree{W}\ \isabound{{\isasymDelta}{\isacharprime}{\kern0pt}}{\isacharsemicolon}{\kern0pt}\ {\isasymAnd}\isabound{{\isasymphi}}{\isachardot}{\kern0pt}\ \isavar{{\isasymDelta}}\ {\isasymturnstile}\ \isabound{{\isasymphi}}\ {\isasymLongrightarrow}\ \isabound{{\isasymDelta}{\isacharprime}{\kern0pt}}\ {\isasymturnstile}\ \isabound{{\isasymphi}}{\isacharsemicolon}{\kern0pt}\ \isabound{{\isasymDelta}{\isacharprime}{\kern0pt}}\ {\isasymturnstile}\ \isafree{sS}\ \isabound{z}{\isacharsemicolon}{\kern0pt}\ \isabound{{\isasymDelta}{\isacharprime}{\kern0pt}}\ {\isasymturnstile}\ \isafree{sMem}\ \isabound{z}\ {\isacharparenleft}{\kern0pt}\isaconst{gml{\isacharunderscore}{\kern0pt}sig}\ \isavar{a}\ \isavar{b}{\isacharparenright}{\kern0pt}{\isasymrbrakk}\ {\isasymLongrightarrow}\ \isabound{{\isasymDelta}{\isacharprime}{\kern0pt}}\ {\isasymturnstile}\ \isafree{sS}\ {\isacharparenleft}{\kern0pt}\isaconst{bsub}\ \isabound{z}\ \isavar{C}{\isacharparenright}{\kern0pt}{\isacharsemicolon}{\kern0pt}\ \isafree{W}\ \isavar{d}{\isacharsemicolon}{\kern0pt}\ {\isasymAnd}\isabound{{\isasymDelta}{\isacharprime}{\kern0pt}}\ \isabound{x}\ \isabound{y}{\isachardot}{\kern0pt}\ {\isasymlbrakk}\isaconst{wfcW}\ \isafree{W}\ \isabound{{\isasymDelta}{\isacharprime}{\kern0pt}}{\isacharsemicolon}{\kern0pt}\ {\isasymAnd}\isabound{{\isasymphi}}{\isachardot}{\kern0pt}\ \isavar{{\isasymDelta}}\ {\isasymturnstile}\ \isabound{{\isasymphi}}\ {\isasymLongrightarrow}\ \isabound{{\isasymDelta}{\isacharprime}{\kern0pt}}\ {\isasymturnstile}\ \isabound{{\isasymphi}}{\isacharsemicolon}{\kern0pt}\ \isabound{{\isasymDelta}{\isacharprime}{\kern0pt}}\ {\isasymturnstile}\ \isafree{sS}\ \isabound{x}{\isacharsemicolon}{\kern0pt}\ \isabound{{\isasymDelta}{\isacharprime}{\kern0pt}}\ {\isasymturnstile}\ \isafree{sMem}\ \isabound{x}\ \isavar{a}{\isacharsemicolon}{\kern0pt}\ \isabound{{\isasymDelta}{\isacharprime}{\kern0pt}}\ {\isasymturnstile}\ \isafree{sS}\ \isabound{y}{\isacharsemicolon}{\kern0pt}\ \isabound{{\isasymDelta}{\isacharprime}{\kern0pt}}\ {\isasymturnstile}\ \isafree{sMem}\ \isabound{y}\ {\isacharparenleft}{\kern0pt}\isaconst{bsub}\ \isabound{x}\ \isavar{b}{\isacharparenright}{\kern0pt}{\isasymrbrakk}\ {\isasymLongrightarrow}\ \isabound{{\isasymDelta}{\isacharprime}{\kern0pt}}\ {\isasymturnstile}\ \isafree{sMem}\ {\isacharparenleft}{\kern0pt}\isaconst{gml{\isacharunderscore}{\kern0pt}s{\isadigit{2}}}\ \isavar{d}\ \isabound{x}\ \isabound{y}{\isacharparenright}{\kern0pt}\ {\isacharparenleft}{\kern0pt}\isaconst{bsub}\ {\isacharparenleft}{\kern0pt}\isaconst{gml{\isacharunderscore}{\kern0pt}kp}\ \isabound{x}\ \isabound{y}{\isacharparenright}{\kern0pt}\ \isavar{C}{\isacharparenright}{\kern0pt}{\isacharsemicolon}{\kern0pt}\ \isavar{{\isasymDelta}}\ {\isasymturnstile}\ \isafree{sMem}\ \isavar{c}\ {\isacharparenleft}{\kern0pt}\isaconst{gml{\isacharunderscore}{\kern0pt}sig}\ \isavar{a}\ \isavar{b}{\isacharparenright}{\kern0pt}{\isasymrbrakk}\ {\isasymLongrightarrow}\ \isavar{{\isasymDelta}}\ {\isasymturnstile}\ \isafree{sMem}\ {\isacharparenleft}{\kern0pt}\isaconst{gml{\isacharunderscore}{\kern0pt}split}\ \isavar{d}\ \isavar{c}{\isacharparenright}{\kern0pt}\ {\isacharparenleft}{\kern0pt}\isaconst{bsub}\ \isavar{c}\ \isavar{C}{\isacharparenright}{\kern0pt}}%
}%
\SNIP{Hybrids-Paper-Statements:thm:gml-suc-memI2-0}{%
\isakeywordONE{thm}\isamarkupfalse%
\ gml{\isacharunderscore}{\kern0pt}suc{\isacharunderscore}{\kern0pt}memI{\isadigit{2}}%
\isanewline%
}%
\SNIP{Hybrids-Paper-Statements:thm:gml-suc-memI2-1}{%
\isa{\isavar{{\isasymDelta}}\ {\isasymturnstile}\ \isafree{sS}\ \isavar{x}\ {\isasymLongrightarrow}\ \isavar{{\isasymDelta}}\ {\isasymturnstile}\ \isafree{sMem}\ \isavar{x}\ {\isacharparenleft}{\kern0pt}\isaconst{gml{\isacharunderscore}{\kern0pt}suc}\ \isavar{x}{\isacharparenright}{\kern0pt}}%
}%
\SNIP{Hybrids-Paper-Statements:thm:gml-suc-ne0-0}{%
\isakeywordONE{thm}\isamarkupfalse%
\ gml{\isacharunderscore}{\kern0pt}suc{\isacharunderscore}{\kern0pt}ne{\isadigit{0}}%
\isanewline%
}%
\SNIP{Hybrids-Paper-Statements:thm:gml-suc-ne0-1}{%
\isa{{\isasymlbrakk}\isavar{{\isasymDelta}}\ {\isasymturnstile}\ \isafree{sEq}\ {\isacharparenleft}{\kern0pt}\isaconst{gml{\isacharunderscore}{\kern0pt}suc}\ \isavar{m}{\isacharparenright}{\kern0pt}\ \isafree{sEmp}{\isacharsemicolon}{\kern0pt}\ \isavar{{\isasymDelta}}\ {\isasymturnstile}\ \isafree{sS}\ \isavar{m}{\isacharsemicolon}{\kern0pt}\ \isafree{W}\ \isavar{G}{\isasymrbrakk}\ {\isasymLongrightarrow}\ \isavar{{\isasymDelta}}\ {\isasymturnstile}\ \isavar{G}}%
}%
\SNIP{Hybrids-Paper-Statements:thm:gml-uPr-D-0}{%
\isakeywordONE{thm}\isamarkupfalse%
\ gml{\isacharunderscore}{\kern0pt}uPr{\isacharunderscore}{\kern0pt}D%
\isanewline%
}%
\SNIP{Hybrids-Paper-Statements:thm:gml-uPr-D-1}{%
\isa{{\isasymlbrakk}\isaconst{wfcW}\ \isafree{W}\ \isavar{{\isasymDelta}}{\isacharsemicolon}{\kern0pt}\ \isavar{{\isasymDelta}}\ {\isasymturnstile}\ \isafree{sS}\ \isavar{p}{\isacharsemicolon}{\kern0pt}\ \isavar{{\isasymDelta}}\ {\isasymturnstile}\ \isafree{sS}\ \isavar{i}{\isacharsemicolon}{\kern0pt}\ \isavar{{\isasymDelta}}\ {\isasymturnstile}\ \isafree{sS}\ \isavar{v}{\isacharsemicolon}{\kern0pt}\ \isavar{{\isasymDelta}}\ {\isasymturnstile}\ \isaconst{gml{\isacharunderscore}{\kern0pt}uPr}\ \isavar{p}\ \isavar{i}\ \isavar{v}{\isasymrbrakk}\ {\isasymLongrightarrow}\ \isavar{{\isasymDelta}}\ {\isasymturnstile}\ \isafree{sEq}\ \isavar{p}\ {\isacharparenleft}{\kern0pt}\isaconst{gml{\isacharunderscore}{\kern0pt}kp}\ \isavar{i}\ \isavar{v}{\isacharparenright}{\kern0pt}}%
}%
\SNIP{Hybrids-Paper-Statements:thm:gml-uniE-0}{%
\isakeywordONE{thm}\isamarkupfalse%
\ gml{\isacharunderscore}{\kern0pt}uniE%
\isanewline%
}%
\SNIP{Hybrids-Paper-Statements:thm:gml-uniE-1}{%
\isa{{\isasymlbrakk}\isaconst{wfcW}\ \isafree{W}\ \isavar{{\isasymDelta}}{\isacharsemicolon}{\kern0pt}\ \isavar{{\isasymDelta}}\ {\isasymturnstile}\ \isafree{sMem}\ \isavar{x}\ {\isacharparenleft}{\kern0pt}\isafree{sUni}\ \isavar{a}{\isacharparenright}{\kern0pt}{\isacharsemicolon}{\kern0pt}\ \isavar{{\isasymDelta}}\ {\isasymturnstile}\ \isafree{sS}\ \isavar{a}{\isacharsemicolon}{\kern0pt}\ {\isasymAnd}\isabound{{\isasymDelta}{\isacharprime}{\kern0pt}}\ \isabound{y}{\isachardot}{\kern0pt}\ {\isasymlbrakk}\isaconst{wfcW}\ \isafree{W}\ \isabound{{\isasymDelta}{\isacharprime}{\kern0pt}}{\isacharsemicolon}{\kern0pt}\ {\isasymAnd}\isabound{{\isasymphi}}{\isachardot}{\kern0pt}\ \isavar{{\isasymDelta}}\ {\isasymturnstile}\ \isabound{{\isasymphi}}\ {\isasymLongrightarrow}\ \isabound{{\isasymDelta}{\isacharprime}{\kern0pt}}\ {\isasymturnstile}\ \isabound{{\isasymphi}}{\isacharsemicolon}{\kern0pt}\ \isabound{{\isasymDelta}{\isacharprime}{\kern0pt}}\ {\isasymturnstile}\ \isafree{sS}\ \isabound{y}{\isacharsemicolon}{\kern0pt}\ \isabound{{\isasymDelta}{\isacharprime}{\kern0pt}}\ {\isasymturnstile}\ \isafree{sMem}\ \isabound{y}\ \isavar{a}{\isacharsemicolon}{\kern0pt}\ \isabound{{\isasymDelta}{\isacharprime}{\kern0pt}}\ {\isasymturnstile}\ \isafree{sMem}\ \isavar{x}\ \isabound{y}{\isasymrbrakk}\ {\isasymLongrightarrow}\ \isabound{{\isasymDelta}{\isacharprime}{\kern0pt}}\ {\isasymturnstile}\ \isavar{G}{\isasymrbrakk}\ {\isasymLongrightarrow}\ \isavar{{\isasymDelta}}\ {\isasymturnstile}\ \isavar{G}}%
}%
\SNIP{Hybrids-Paper-Statements:thm:gml-unv-id-0}{%
\isakeywordONE{thm}\isamarkupfalse%
\ gml{\isacharunderscore}{\kern0pt}unv{\isacharunderscore}{\kern0pt}id%
\isanewline%
}%
\SNIP{Hybrids-Paper-Statements:thm:gml-unv-id-1}{%
\isa{{\isasymlbrakk}\isaconst{wfcW}\ \isafree{W}\ \isavar{{\isasymDelta}}{\isacharsemicolon}{\kern0pt}\ \isavar{{\isasymDelta}}\ {\isasymturnstile}\ \isafree{sS}\ \isavar{u}{\isacharsemicolon}{\kern0pt}\ \isavar{{\isasymDelta}}\ {\isasymturnstile}\ \isaconst{gml{\isacharunderscore}{\kern0pt}UnivF}\ \isavar{u}{\isacharsemicolon}{\kern0pt}\ \isavar{{\isasymDelta}}\ {\isasymturnstile}\ \isafree{sMem}\ \isavar{a}\ \isavar{u}{\isacharsemicolon}{\kern0pt}\ \isavar{{\isasymDelta}}\ {\isasymturnstile}\ \isafree{sMem}\ \isavar{x}\ \isavar{a}{\isacharsemicolon}{\kern0pt}\ \isavar{{\isasymDelta}}\ {\isasymturnstile}\ \isafree{sMem}\ \isavar{y}\ \isavar{a}{\isasymrbrakk}\ {\isasymLongrightarrow}\ \isavar{{\isasymDelta}}\ {\isasymturnstile}\ \isafree{sMem}\ {\isacharparenleft}{\kern0pt}\isaconst{gml{\isacharunderscore}{\kern0pt}idS}\ \isavar{x}\ \isavar{y}{\isacharparenright}{\kern0pt}\ \isavar{u}}%
}%
\SNIP{Hybrids-Paper-Statements:thm:gml-unv-pi-0}{%
\isakeywordONE{thm}\isamarkupfalse%
\ gml{\isacharunderscore}{\kern0pt}unv{\isacharunderscore}{\kern0pt}pi%
\isanewline%
}%
\SNIP{Hybrids-Paper-Statements:thm:gml-unv-pi-1}{%
\isa{{\isasymlbrakk}\isaconst{wfcW}\ \isafree{W}\ \isavar{{\isasymDelta}}{\isacharsemicolon}{\kern0pt}\ \isavar{{\isasymDelta}}\ {\isasymturnstile}\ \isafree{sS}\ \isavar{u}{\isacharsemicolon}{\kern0pt}\ \isavar{{\isasymDelta}}\ {\isasymturnstile}\ \isaconst{gml{\isacharunderscore}{\kern0pt}Univ}\ \isavar{u}{\isacharsemicolon}{\kern0pt}\ \isavar{{\isasymDelta}}\ {\isasymturnstile}\ \isafree{sS}\ \isavar{a}{\isacharsemicolon}{\kern0pt}\ \isavar{{\isasymDelta}}\ {\isasymturnstile}\ \isafree{sMem}\ \isavar{a}\ \isavar{u}{\isacharsemicolon}{\kern0pt}\ \isafree{W}\ \isavar{b}{\isacharsemicolon}{\kern0pt}\ {\isasymAnd}\isabound{{\isasymDelta}{\isacharprime}{\kern0pt}}\ \isabound{x}{\isachardot}{\kern0pt}\ {\isasymlbrakk}\isaconst{wfcW}\ \isafree{W}\ \isabound{{\isasymDelta}{\isacharprime}{\kern0pt}}{\isacharsemicolon}{\kern0pt}\ {\isasymAnd}\isabound{{\isasymphi}}{\isachardot}{\kern0pt}\ \isavar{{\isasymDelta}}\ {\isasymturnstile}\ \isabound{{\isasymphi}}\ {\isasymLongrightarrow}\ \isabound{{\isasymDelta}{\isacharprime}{\kern0pt}}\ {\isasymturnstile}\ \isabound{{\isasymphi}}{\isacharsemicolon}{\kern0pt}\ \isabound{{\isasymDelta}{\isacharprime}{\kern0pt}}\ {\isasymturnstile}\ \isafree{sS}\ \isabound{x}{\isacharsemicolon}{\kern0pt}\ \isabound{{\isasymDelta}{\isacharprime}{\kern0pt}}\ {\isasymturnstile}\ \isafree{sMem}\ \isabound{x}\ \isavar{a}{\isasymrbrakk}\ {\isasymLongrightarrow}\ \isabound{{\isasymDelta}{\isacharprime}{\kern0pt}}\ {\isasymturnstile}\ \isafree{sMem}\ {\isacharparenleft}{\kern0pt}\isaconst{bsub}\ \isabound{x}\ \isavar{b}{\isacharparenright}{\kern0pt}\ \isavar{u}{\isasymrbrakk}\ {\isasymLongrightarrow}\ \isavar{{\isasymDelta}}\ {\isasymturnstile}\ \isafree{sMem}\ {\isacharparenleft}{\kern0pt}\isaconst{gml{\isacharunderscore}{\kern0pt}pi}\ \isavar{a}\ \isavar{b}{\isacharparenright}{\kern0pt}\ \isavar{u}}%
}%
\SNIP{Hybrids-Paper-Statements:thm:gml-unv-plus-0}{%
\isakeywordONE{thm}\isamarkupfalse%
\ gml{\isacharunderscore}{\kern0pt}unv{\isacharunderscore}{\kern0pt}plus%
\isanewline%
}%
\SNIP{Hybrids-Paper-Statements:thm:gml-unv-plus-1}{%
\isa{{\isasymlbrakk}\isaconst{wfcW}\ \isafree{W}\ \isavar{{\isasymDelta}}{\isacharsemicolon}{\kern0pt}\ \isavar{{\isasymDelta}}\ {\isasymturnstile}\ \isafree{sS}\ \isavar{u}{\isacharsemicolon}{\kern0pt}\ \isavar{{\isasymDelta}}\ {\isasymturnstile}\ \isaconst{gml{\isacharunderscore}{\kern0pt}UnivF}\ \isavar{u}{\isacharsemicolon}{\kern0pt}\ \isavar{{\isasymDelta}}\ {\isasymturnstile}\ \isafree{sMem}\ \isavar{a}\ \isavar{u}{\isacharsemicolon}{\kern0pt}\ \isavar{{\isasymDelta}}\ {\isasymturnstile}\ \isafree{sMem}\ \isavar{b}\ \isavar{u}{\isasymrbrakk}\ {\isasymLongrightarrow}\ \isavar{{\isasymDelta}}\ {\isasymturnstile}\ \isafree{sMem}\ {\isacharparenleft}{\kern0pt}\isaconst{gml{\isacharunderscore}{\kern0pt}plus}\ \isavar{a}\ \isavar{b}{\isacharparenright}{\kern0pt}\ \isavar{u}}%
}%
\SNIP{Hybrids-Paper-Statements:thm:gml-unv-sig-0}{%
\isakeywordONE{thm}\isamarkupfalse%
\ gml{\isacharunderscore}{\kern0pt}unv{\isacharunderscore}{\kern0pt}sig%
\isanewline%
}%
\SNIP{Hybrids-Paper-Statements:thm:gml-unv-sig-1}{%
\isa{{\isasymlbrakk}\isaconst{wfcW}\ \isafree{W}\ \isavar{{\isasymDelta}}{\isacharsemicolon}{\kern0pt}\ \isavar{{\isasymDelta}}\ {\isasymturnstile}\ \isafree{sS}\ \isavar{u}{\isacharsemicolon}{\kern0pt}\ \isavar{{\isasymDelta}}\ {\isasymturnstile}\ \isaconst{gml{\isacharunderscore}{\kern0pt}Univ}\ \isavar{u}{\isacharsemicolon}{\kern0pt}\ \isavar{{\isasymDelta}}\ {\isasymturnstile}\ \isafree{sMem}\ \isavar{a}\ \isavar{u}{\isacharsemicolon}{\kern0pt}\ \isafree{W}\ \isavar{b}{\isacharsemicolon}{\kern0pt}\ {\isasymAnd}\isabound{{\isasymDelta}{\isacharprime}{\kern0pt}}\ \isabound{x}{\isachardot}{\kern0pt}\ {\isasymlbrakk}\isaconst{wfcW}\ \isafree{W}\ \isabound{{\isasymDelta}{\isacharprime}{\kern0pt}}{\isacharsemicolon}{\kern0pt}\ {\isasymAnd}\isabound{{\isasymphi}}{\isachardot}{\kern0pt}\ \isavar{{\isasymDelta}}\ {\isasymturnstile}\ \isabound{{\isasymphi}}\ {\isasymLongrightarrow}\ \isabound{{\isasymDelta}{\isacharprime}{\kern0pt}}\ {\isasymturnstile}\ \isabound{{\isasymphi}}{\isacharsemicolon}{\kern0pt}\ \isabound{{\isasymDelta}{\isacharprime}{\kern0pt}}\ {\isasymturnstile}\ \isafree{sS}\ \isabound{x}{\isacharsemicolon}{\kern0pt}\ \isabound{{\isasymDelta}{\isacharprime}{\kern0pt}}\ {\isasymturnstile}\ \isafree{sMem}\ \isabound{x}\ \isavar{a}{\isasymrbrakk}\ {\isasymLongrightarrow}\ \isabound{{\isasymDelta}{\isacharprime}{\kern0pt}}\ {\isasymturnstile}\ \isafree{sMem}\ {\isacharparenleft}{\kern0pt}\isaconst{bsub}\ \isabound{x}\ \isavar{b}{\isacharparenright}{\kern0pt}\ \isavar{u}{\isasymrbrakk}\ {\isasymLongrightarrow}\ \isavar{{\isasymDelta}}\ {\isasymturnstile}\ \isafree{sMem}\ {\isacharparenleft}{\kern0pt}\isaconst{gml{\isacharunderscore}{\kern0pt}sig}\ \isavar{a}\ \isavar{b}{\isacharparenright}{\kern0pt}\ \isavar{u}}%
}%
\SNIP{Hybrids-Paper-Statements:thm:gml-uu-memI-0}{%
\isakeywordONE{thm}\isamarkupfalse%
\ gml{\isacharunderscore}{\kern0pt}uu{\isacharunderscore}{\kern0pt}memI%
\isanewline%
}%
\SNIP{Hybrids-Paper-Statements:thm:gml-uu-memI-1}{%
\isa{{\isasymlbrakk}\isavar{{\isasymDelta}}\ {\isasymturnstile}\ \isafree{sMem}\ {\isacharparenleft}{\kern0pt}\isaconst{gml{\isacharunderscore}{\kern0pt}kp}\ \isavar{x}\ \isavar{y}{\isacharparenright}{\kern0pt}\ \isavar{f}{\isacharsemicolon}{\kern0pt}\ \isavar{{\isasymDelta}}\ {\isasymturnstile}\ \isafree{sS}\ \isavar{x}{\isacharsemicolon}{\kern0pt}\ \isavar{{\isasymDelta}}\ {\isasymturnstile}\ \isafree{sS}\ \isavar{y}{\isacharsemicolon}{\kern0pt}\ \isavar{{\isasymDelta}}\ {\isasymturnstile}\ \isafree{sS}\ \isavar{f}{\isasymrbrakk}\ {\isasymLongrightarrow}\ \isavar{{\isasymDelta}}\ {\isasymturnstile}\ \isafree{sMem}\ \isavar{y}\ {\isacharparenleft}{\kern0pt}\isaconst{gml{\isacharunderscore}{\kern0pt}uu}\ \isavar{f}{\isacharparenright}{\kern0pt}}%
}%
\SNIP{Hybrids-Paper-Statements:thm:gml-vn-irr-0}{%
\isakeywordONE{thm}\isamarkupfalse%
\ gml{\isacharunderscore}{\kern0pt}vn{\isacharunderscore}{\kern0pt}irr%
\isanewline%
}%
\SNIP{Hybrids-Paper-Statements:thm:gml-vn-irr-1}{%
\isa{{\isasymlbrakk}\isavar{j}\ {\isasymle}\ \isavar{k}{\isacharsemicolon}{\kern0pt}\ \isaconst{wfcW}\ \isafree{W}\ \isavar{{\isasymDelta}}{\isasymrbrakk}\ {\isasymLongrightarrow}\ \isavar{{\isasymDelta}}\ {\isasymturnstile}\ \isactrlbold {\isasymnot}\isafree{sMem}\ {\isacharparenleft}{\kern0pt}\isaconst{gml{\isacharunderscore}{\kern0pt}vn}\ \isavar{k}{\isacharparenright}{\kern0pt}\ {\isacharparenleft}{\kern0pt}\isaconst{gml{\isacharunderscore}{\kern0pt}vn}\ \isavar{j}{\isacharparenright}{\kern0pt}}%
}%
\SNIP{Hybrids-Paper-Statements:thm:gml-vn-mem-0}{%
\isakeywordONE{thm}\isamarkupfalse%
\ gml{\isacharunderscore}{\kern0pt}vn{\isacharunderscore}{\kern0pt}mem%
\isanewline%
}%
\SNIP{Hybrids-Paper-Statements:thm:gml-vn-mem-1}{%
\isa{\isavar{m}\ {\isacharless}{\kern0pt}\ \isavar{k}\ {\isasymLongrightarrow}\ \isavar{{\isasymDelta}}\ {\isasymturnstile}\ \isafree{sMem}\ {\isacharparenleft}{\kern0pt}\isaconst{gml{\isacharunderscore}{\kern0pt}vn}\ \isavar{m}{\isacharparenright}{\kern0pt}\ {\isacharparenleft}{\kern0pt}\isaconst{gml{\isacharunderscore}{\kern0pt}vn}\ \isavar{k}{\isacharparenright}{\kern0pt}}%
}%
\SNIP{Hybrids-Paper-Statements:thm:gml-vn-ne-0}{%
\isakeywordONE{thm}\isamarkupfalse%
\ gml{\isacharunderscore}{\kern0pt}vn{\isacharunderscore}{\kern0pt}ne%
\isanewline%
}%
\SNIP{Hybrids-Paper-Statements:thm:gml-vn-ne-1}{%
\isa{{\isasymlbrakk}\isavar{m}\ {\isasymnoteq}\ \isavar{m{\isacharprime}{\kern0pt}}{\isacharsemicolon}{\kern0pt}\ \isaconst{wfcW}\ \isafree{W}\ \isavar{{\isasymDelta}}{\isasymrbrakk}\ {\isasymLongrightarrow}\ \isavar{{\isasymDelta}}\ {\isasymturnstile}\ \isactrlbold {\isasymnot}\isafree{sEq}\ {\isacharparenleft}{\kern0pt}\isaconst{gml{\isacharunderscore}{\kern0pt}vn}\ \isavar{m}{\isacharparenright}{\kern0pt}\ {\isacharparenleft}{\kern0pt}\isaconst{gml{\isacharunderscore}{\kern0pt}vn}\ \isavar{m{\isacharprime}{\kern0pt}}{\isacharparenright}{\kern0pt}}%
}%
\SNIP{Hybrids-Paper-Statements:thm:gmt-prj-tup-0}{%
\isakeywordONE{thm}\isamarkupfalse%
\ gmt{\isacharunderscore}{\kern0pt}prj{\isacharunderscore}{\kern0pt}tup%
\isanewline%
}%
\SNIP{Hybrids-Paper-Statements:thm:gmt-prj-tup-1}{%
\isa{{\isasymlbrakk}\isaconst{wfcW}\ \isafree{W}\ \isavar{{\isasymDelta}}{\isacharsemicolon}{\kern0pt}\ {\isasymforall}\isabound{i}{\isacharless}{\kern0pt}\isaconst{length}\ \isavar{xs}{\isachardot}{\kern0pt}\ \isavar{{\isasymDelta}}\ {\isasymturnstile}\ \isafree{sS}\ {\isacharparenleft}{\kern0pt}\isavar{xs}\ {\isacharbang}{\kern0pt}\ \isabound{i}{\isacharparenright}{\kern0pt}{\isacharsemicolon}{\kern0pt}\ \isavar{k}\ {\isacharless}{\kern0pt}\ \isaconst{length}\ \isavar{xs}{\isasymrbrakk}\ {\isasymLongrightarrow}\ \isavar{{\isasymDelta}}\ {\isasymturnstile}\ \isafree{sEq}\ {\isacharparenleft}{\kern0pt}\isaconst{gmt{\isacharunderscore}{\kern0pt}prj}\ \isavar{k}\ {\isacharparenleft}{\kern0pt}\isaconst{gmt{\isacharunderscore}{\kern0pt}tup}\ \isavar{xs}{\isacharparenright}{\kern0pt}{\isacharparenright}{\kern0pt}\ {\isacharparenleft}{\kern0pt}\isavar{xs}\ {\isacharbang}{\kern0pt}\ \isavar{k}{\isacharparenright}{\kern0pt}}%
}%
\SNIP{Hybrids-Paper-Statements:thm:gtg-A-Q-0}{%
\isakeywordONE{thm}\isamarkupfalse%
\ gtg{\isacharunderscore}{\kern0pt}A{\isacharunderscore}{\kern0pt}Q%
\isanewline%
}%
\SNIP{Hybrids-Paper-Statements:thm:gtg-A-Q-1}{%
\isa{{\isasymlbrakk}\isaconst{wfcW}\ \isafree{W}\ \isavar{{\isasymGamma}}{\isacharsemicolon}{\kern0pt}\ \isavar{{\isasymGamma}}\ {\isasymturnstile}\ \isaconst{gtg{\isacharunderscore}{\kern0pt}A}{\isacharsemicolon}{\kern0pt}\ \isavar{{\isasymGamma}}\ {\isasymturnstile}\ \isafree{sS}\ \isavar{u}{\isacharsemicolon}{\kern0pt}\ \isavar{{\isasymGamma}}\ {\isasymturnstile}\ \isaconst{gml{\isacharunderscore}{\kern0pt}Univ{\isadigit{0}}}\ \isavar{u}{\isasymrbrakk}\ {\isasymLongrightarrow}\ \isavar{{\isasymGamma}}\ {\isasymturnstile}\ \isaconst{gtg{\isacharunderscore}{\kern0pt}Q}\ \isavar{k}\ \isavar{u}}%
}%
\SNIP{Hybrids-Paper-Statements:thm:gtg-Q-mono-0}{%
\isakeywordONE{thm}\isamarkupfalse%
\ gtg{\isacharunderscore}{\kern0pt}Q{\isacharunderscore}{\kern0pt}mono%
\isanewline%
}%
\SNIP{Hybrids-Paper-Statements:thm:gtg-Q-mono-1}{%
\isa{{\isasymlbrakk}\isaconst{wfcW}\ \isafree{W}\ \isavar{{\isasymGamma}}{\isacharsemicolon}{\kern0pt}\ \isavar{j}\ {\isasymle}\ \isavar{k}{\isacharsemicolon}{\kern0pt}\ \isavar{{\isasymGamma}}\ {\isasymturnstile}\ \isaconst{gtg{\isacharunderscore}{\kern0pt}Q}\ \isavar{k}\ \isavar{u}{\isasymrbrakk}\ {\isasymLongrightarrow}\ \isavar{{\isasymGamma}}\ {\isasymturnstile}\ \isaconst{gtg{\isacharunderscore}{\kern0pt}Q}\ \isavar{j}\ \isavar{u}}%
}%
\SNIP{Hybrids-Paper-Statements:thm:gtg-R-allE-0}{%
\isakeywordONE{thm}\isamarkupfalse%
\ gtg{\isacharunderscore}{\kern0pt}R{\isacharunderscore}{\kern0pt}allE%
\isanewline%
}%
\SNIP{Hybrids-Paper-Statements:thm:gtg-R-allE-1}{%
\isa{{\isasymlbrakk}\isavar{{\isasymDelta}}\ {\isasymturnstile}\ \isaconst{gtg{\isacharunderscore}{\kern0pt}R}\ \isavar{K}\ \isavar{{\isasymsigma}}\ {\isacharparenleft}{\kern0pt}\isaconst{trm{\isacharunderscore}{\kern0pt}all{\isacharunderscore}{\kern0pt}prim{\isachardot}{\kern0pt}trmAll}\ {\isadigit{1}}{\isadigit{1}}\ \isavar{a}{\isacharparenright}{\kern0pt}{\isacharsemicolon}{\kern0pt}\ \isavar{{\isasymDelta}}\ {\isasymturnstile}\ \isafree{sS}\ \isavar{x}{\isacharsemicolon}{\kern0pt}\ \isavar{{\isasymDelta}}\ {\isasymturnstile}\ \isafree{sMem}\ \isavar{x}\ {\isacharparenleft}{\kern0pt}\isavar{{\isasymsigma}}\ \isavar{K}{\isacharparenright}{\kern0pt}{\isasymrbrakk}\ {\isasymLongrightarrow}\ \isavar{{\isasymDelta}}\ {\isasymturnstile}\ \isaconst{gtg{\isacharunderscore}{\kern0pt}R}\ {\isacharparenleft}{\kern0pt}\isaconst{Suc}\ \isavar{K}{\isacharparenright}{\kern0pt}\ {\isacharparenleft}{\kern0pt}\isaconst{case{\isacharunderscore}{\kern0pt}nat}\ \isavar{x}\ \isavar{{\isasymsigma}}{\isacharparenright}{\kern0pt}\ \isavar{a}}%
}%
\SNIP{Hybrids-Paper-Statements:thm:gtg-R-allI-0}{%
\isakeywordONE{thm}\isamarkupfalse%
\ gtg{\isacharunderscore}{\kern0pt}R{\isacharunderscore}{\kern0pt}allI%
\isanewline%
}%
\SNIP{Hybrids-Paper-Statements:thm:gtg-R-allI-1}{%
\isa{{\isasymlbrakk}\isaconst{wfcW}\ \isafree{W}\ \isavar{{\isasymDelta}}{\isacharsemicolon}{\kern0pt}\ \isavar{{\isasymDelta}}\ {\isasymturnstile}\ \isafree{sS}\ {\isacharparenleft}{\kern0pt}\isavar{{\isasymsigma}}\ \isavar{K}{\isacharparenright}{\kern0pt}{\isacharsemicolon}{\kern0pt}\ {\isasymAnd}\isabound{i}{\isachardot}{\kern0pt}\ \isafree{W}\ {\isacharparenleft}{\kern0pt}\isavar{{\isasymsigma}}\ \isabound{i}{\isacharparenright}{\kern0pt}{\isacharsemicolon}{\kern0pt}\ {\isasymAnd}\isabound{{\isasymDelta}{\isacharprime}{\kern0pt}}\ \isabound{x}{\isachardot}{\kern0pt}\ {\isasymlbrakk}\isaconst{wfcW}\ \isafree{W}\ \isabound{{\isasymDelta}{\isacharprime}{\kern0pt}}{\isacharsemicolon}{\kern0pt}\ {\isasymAnd}\isabound{{\isasymphi}}{\isachardot}{\kern0pt}\ \isavar{{\isasymDelta}}\ {\isasymturnstile}\ \isabound{{\isasymphi}}\ {\isasymLongrightarrow}\ \isabound{{\isasymDelta}{\isacharprime}{\kern0pt}}\ {\isasymturnstile}\ \isabound{{\isasymphi}}{\isacharsemicolon}{\kern0pt}\ \isabound{{\isasymDelta}{\isacharprime}{\kern0pt}}\ {\isasymturnstile}\ \isafree{sS}\ \isabound{x}{\isacharsemicolon}{\kern0pt}\ \isabound{{\isasymDelta}{\isacharprime}{\kern0pt}}\ {\isasymturnstile}\ \isafree{sMem}\ \isabound{x}\ {\isacharparenleft}{\kern0pt}\isavar{{\isasymsigma}}\ \isavar{K}{\isacharparenright}{\kern0pt}{\isasymrbrakk}\ {\isasymLongrightarrow}\ \isabound{{\isasymDelta}{\isacharprime}{\kern0pt}}\ {\isasymturnstile}\ \isaconst{gtg{\isacharunderscore}{\kern0pt}R}\ {\isacharparenleft}{\kern0pt}\isaconst{Suc}\ \isavar{K}{\isacharparenright}{\kern0pt}\ {\isacharparenleft}{\kern0pt}\isaconst{case{\isacharunderscore}{\kern0pt}nat}\ \isabound{x}\ \isavar{{\isasymsigma}}{\isacharparenright}{\kern0pt}\ \isavar{a}{\isasymrbrakk}\ {\isasymLongrightarrow}\ \isavar{{\isasymDelta}}\ {\isasymturnstile}\ \isaconst{gtg{\isacharunderscore}{\kern0pt}R}\ \isavar{K}\ \isavar{{\isasymsigma}}\ {\isacharparenleft}{\kern0pt}\isaconst{trm{\isacharunderscore}{\kern0pt}all{\isacharunderscore}{\kern0pt}prim{\isachardot}{\kern0pt}trmAll}\ {\isadigit{1}}{\isadigit{1}}\ \isavar{a}{\isacharparenright}{\kern0pt}}%
}%
\SNIP{Hybrids-Paper-Statements:thm:gtg-R-cPr-0}{%
\isakeywordONE{thm}\isamarkupfalse%
\ gtg{\isacharunderscore}{\kern0pt}R{\isacharunderscore}{\kern0pt}cPr%
\isanewline%
}%
\SNIP{Hybrids-Paper-Statements:thm:gtg-R-cPr-1}{%
\isa{{\isasymlbrakk}\isaconst{wfcW}\ \isafree{W}\ \isavar{{\isasymDelta}}{\isacharsemicolon}{\kern0pt}\ \isavar{{\isasymDelta}}\ {\isasymturnstile}\ \isafree{sS}\ {\isacharparenleft}{\kern0pt}\isavar{{\isasymtau}}\ \isavar{k}{\isacharparenright}{\kern0pt}{\isacharsemicolon}{\kern0pt}\ \isavar{{\isasymDelta}}\ {\isasymturnstile}\ \isaconst{gml{\isacharunderscore}{\kern0pt}uTr}\ {\isacharparenleft}{\kern0pt}\isavar{{\isasymtau}}\ \isavar{k}{\isacharparenright}{\kern0pt}{\isacharsemicolon}{\kern0pt}\ \isavar{{\isasymDelta}}\ {\isasymturnstile}\ \isafree{sMem}\ {\isacharparenleft}{\kern0pt}\isavar{{\isasymtau}}\ {\isadigit{0}}{\isacharparenright}{\kern0pt}\ {\isacharparenleft}{\kern0pt}\isavar{{\isasymtau}}\ \isavar{k}{\isacharparenright}{\kern0pt}{\isacharsemicolon}{\kern0pt}\ \isavar{{\isasymDelta}}\ {\isasymturnstile}\ \isafree{sMem}\ {\isacharparenleft}{\kern0pt}\isavar{{\isasymtau}}\ {\isacharparenleft}{\kern0pt}\isaconst{Suc}\ {\isadigit{0}}{\isacharparenright}{\kern0pt}{\isacharparenright}{\kern0pt}\ {\isacharparenleft}{\kern0pt}\isavar{{\isasymtau}}\ \isavar{k}{\isacharparenright}{\kern0pt}{\isacharsemicolon}{\kern0pt}\ \isavar{{\isasymDelta}}\ {\isasymturnstile}\ \isafree{sMem}\ {\isacharparenleft}{\kern0pt}\isavar{{\isasymtau}}\ {\isadigit{2}}{\isacharparenright}{\kern0pt}\ {\isacharparenleft}{\kern0pt}\isavar{{\isasymtau}}\ \isavar{k}{\isacharparenright}{\kern0pt}{\isasymrbrakk}\ {\isasymLongrightarrow}\ {\isacharparenleft}{\kern0pt}\isavar{{\isasymDelta}}\ {\isasymturnstile}\ \isaconst{gtg{\isacharunderscore}{\kern0pt}R}\ \isavar{k}\ \isavar{{\isasymtau}}\ {\isacharparenleft}{\kern0pt}\isaconst{gtg{\isacharunderscore}{\kern0pt}cPr}\ {\isacharparenleft}{\kern0pt}\isaconst{trmVar}\ {\isadigit{2}}{\isacharparenright}{\kern0pt}\ {\isacharparenleft}{\kern0pt}\isaconst{trmVar}\ {\isadigit{1}}{\isacharparenright}{\kern0pt}\ \isactrlbold v\isactrlsub {\isadigit{0}}{\isacharparenright}{\kern0pt}{\isacharparenright}{\kern0pt}\ {\isacharequal}{\kern0pt}\ {\isacharparenleft}{\kern0pt}\isavar{{\isasymDelta}}\ {\isasymturnstile}\ \isaconst{gml{\isacharunderscore}{\kern0pt}uPr}\ {\isacharparenleft}{\kern0pt}\isavar{{\isasymtau}}\ {\isadigit{2}}{\isacharparenright}{\kern0pt}\ {\isacharparenleft}{\kern0pt}\isavar{{\isasymtau}}\ {\isacharparenleft}{\kern0pt}\isaconst{Suc}\ {\isadigit{0}}{\isacharparenright}{\kern0pt}{\isacharparenright}{\kern0pt}\ {\isacharparenleft}{\kern0pt}\isavar{{\isasymtau}}\ {\isadigit{0}}{\isacharparenright}{\kern0pt}{\isacharparenright}{\kern0pt}}%
}%
\SNIP{Hybrids-Paper-Statements:thm:gtg-R-closed-gzms-0}{%
\isakeywordONE{thm}\isamarkupfalse%
\ gtg{\isacharunderscore}{\kern0pt}R{\isacharunderscore}{\kern0pt}closed{\isacharunderscore}{\kern0pt}gzms%
\isanewline%
}%
\SNIP{Hybrids-Paper-Statements:thm:gtg-R-closed-gzms-1}{%
\isa{{\isasymlbrakk}\isaconst{Syntax{\isacharunderscore}{\kern0pt}Term{\isachardot}{\kern0pt}closed}\ \isavar{{\isasymphi}}{\isacharsemicolon}{\kern0pt}\ \isaconst{zf{\isacharunderscore}{\kern0pt}syntax{\isachardot}{\kern0pt}zz{\isacharunderscore}{\kern0pt}zwf}\ {\isasymlbrace}\isaconst{roNot}{\isasymrbrace}\ {\isasymlbrace}\isaconst{roOr}{\isasymrbrace}\ {\isasymlbrace}\isaconst{roEq}{\isasymrbrace}\ {\isadigit{1}}{\isadigit{0}}\ {\isadigit{1}}{\isadigit{1}}\ \isavar{{\isasymphi}}{\isasymrbrakk}\ {\isasymLongrightarrow}\ \isaconst{gtg{\isacharunderscore}{\kern0pt}R}\ {\isadigit{0}}\ {\isacharparenleft}{\kern0pt}{\isasymlambda}{\isacharunderscore}{\kern0pt}{\isachardot}{\kern0pt}\ \isavar{V}{\isacharparenright}{\kern0pt}\ \isavar{{\isasymphi}}\ {\isacharequal}{\kern0pt}\ \isaconst{gzms}\ {\isacharbrackleft}{\kern0pt}\isavar{V}{\isacharbrackright}{\kern0pt}\ {\isasymdownharpoonleft}\ \isaconst{gz{\isacharunderscore}{\kern0pt}tr}\ {\isacharparenleft}{\kern0pt}\isaconst{gtg{\isacharunderscore}{\kern0pt}rz}\ {\isadigit{0}}\ \isavar{{\isasymphi}}{\isacharparenright}{\kern0pt}}%
}%
\SNIP{Hybrids-Paper-Statements:thm:gtg-R-dec-0}{%
\isakeywordONE{thm}\isamarkupfalse%
\ gtg{\isacharunderscore}{\kern0pt}R{\isacharunderscore}{\kern0pt}dec%
\isanewline%
}%
\SNIP{Hybrids-Paper-Statements:thm:gtg-R-dec-1}{%
\isa{{\isasymlbrakk}\isaconst{zf{\isacharunderscore}{\kern0pt}syntax{\isachardot}{\kern0pt}zz{\isacharunderscore}{\kern0pt}zwf}\ {\isasymlbrace}\isaconst{roNot}{\isasymrbrace}\ {\isasymlbrace}\isaconst{roOr}{\isasymrbrace}\ {\isasymlbrace}\isaconst{roEq}{\isasymrbrace}\ {\isadigit{1}}{\isadigit{0}}\ {\isadigit{1}}{\isadigit{1}}\ \isavar{{\isasymphi}}{\isacharsemicolon}{\kern0pt}\ \isaconst{wfcW}\ \isafree{W}\ \isavar{{\isasymDelta}}{\isacharsemicolon}{\kern0pt}\ {\isasymAnd}\isabound{i}{\isachardot}{\kern0pt}\ \isavar{{\isasymDelta}}\ {\isasymturnstile}\ \isafree{sS}\ {\isacharparenleft}{\kern0pt}\isavar{{\isasymsigma}}\ \isabound{i}{\isacharparenright}{\kern0pt}{\isasymrbrakk}\ {\isasymLongrightarrow}\ \isavar{{\isasymDelta}}\ {\isasymturnstile}\ \isaconst{gtg{\isacharunderscore}{\kern0pt}R}\ \isavar{K}\ \isavar{{\isasymsigma}}\ \isavar{{\isasymphi}}\ \isactrlbold B}%
}%
\SNIP{Hybrids-Paper-Statements:thm:gtg-R-exE-0}{%
\isakeywordONE{thm}\isamarkupfalse%
\ gtg{\isacharunderscore}{\kern0pt}R{\isacharunderscore}{\kern0pt}exE%
\isanewline%
}%
\SNIP{Hybrids-Paper-Statements:thm:gtg-R-exE-1}{%
\isa{{\isasymlbrakk}\isaconst{wfcW}\ \isafree{W}\ \isavar{{\isasymDelta}}{\isacharsemicolon}{\kern0pt}\ \isavar{{\isasymDelta}}\ {\isasymturnstile}\ \isaconst{gtg{\isacharunderscore}{\kern0pt}R}\ \isavar{K}\ \isavar{{\isasymsigma}}\ {\isacharparenleft}{\kern0pt}\isactrlbold {\isasymnot}\isaconst{trm{\isacharunderscore}{\kern0pt}all{\isacharunderscore}{\kern0pt}prim{\isachardot}{\kern0pt}trmAll}\ {\isadigit{1}}{\isadigit{1}}\ {\isacharparenleft}{\kern0pt}\isactrlbold {\isasymnot}\isavar{a}{\isacharparenright}{\kern0pt}{\isacharparenright}{\kern0pt}{\isacharsemicolon}{\kern0pt}\ {\isasymAnd}\isabound{{\isasymDelta}{\isacharprime}{\kern0pt}}\ \isabound{x}{\isachardot}{\kern0pt}\ {\isasymlbrakk}\isaconst{wfcW}\ \isafree{W}\ \isabound{{\isasymDelta}{\isacharprime}{\kern0pt}}{\isacharsemicolon}{\kern0pt}\ {\isasymAnd}\isabound{{\isasymphi}}{\isachardot}{\kern0pt}\ \isavar{{\isasymDelta}}\ {\isasymturnstile}\ \isabound{{\isasymphi}}\ {\isasymLongrightarrow}\ \isabound{{\isasymDelta}{\isacharprime}{\kern0pt}}\ {\isasymturnstile}\ \isabound{{\isasymphi}}{\isacharsemicolon}{\kern0pt}\ \isabound{{\isasymDelta}{\isacharprime}{\kern0pt}}\ {\isasymturnstile}\ \isafree{sS}\ \isabound{x}{\isacharsemicolon}{\kern0pt}\ \isabound{{\isasymDelta}{\isacharprime}{\kern0pt}}\ {\isasymturnstile}\ \isafree{sMem}\ \isabound{x}\ {\isacharparenleft}{\kern0pt}\isavar{{\isasymsigma}}\ \isavar{K}{\isacharparenright}{\kern0pt}{\isacharsemicolon}{\kern0pt}\ \isabound{{\isasymDelta}{\isacharprime}{\kern0pt}}\ {\isasymturnstile}\ \isaconst{gtg{\isacharunderscore}{\kern0pt}R}\ {\isacharparenleft}{\kern0pt}\isaconst{Suc}\ \isavar{K}{\isacharparenright}{\kern0pt}\ {\isacharparenleft}{\kern0pt}\isaconst{case{\isacharunderscore}{\kern0pt}nat}\ \isabound{x}\ \isavar{{\isasymsigma}}{\isacharparenright}{\kern0pt}\ \isavar{a}{\isasymrbrakk}\ {\isasymLongrightarrow}\ \isabound{{\isasymDelta}{\isacharprime}{\kern0pt}}\ {\isasymturnstile}\ \isavar{G}{\isasymrbrakk}\ {\isasymLongrightarrow}\ \isavar{{\isasymDelta}}\ {\isasymturnstile}\ \isavar{G}}%
}%
\SNIP{Hybrids-Paper-Statements:thm:gtg-R-exI-0}{%
\isakeywordONE{thm}\isamarkupfalse%
\ gtg{\isacharunderscore}{\kern0pt}R{\isacharunderscore}{\kern0pt}exI%
\isanewline%
}%
\SNIP{Hybrids-Paper-Statements:thm:gtg-R-exI-1}{%
\isa{{\isasymlbrakk}\isavar{{\isasymDelta}}\ {\isasymturnstile}\ \isafree{sMem}\ \isavar{x}\ {\isacharparenleft}{\kern0pt}\isavar{{\isasymsigma}}\ \isavar{K}{\isacharparenright}{\kern0pt}{\isacharsemicolon}{\kern0pt}\ \isavar{{\isasymDelta}}\ {\isasymturnstile}\ \isaconst{gtg{\isacharunderscore}{\kern0pt}R}\ {\isacharparenleft}{\kern0pt}\isaconst{Suc}\ \isavar{K}{\isacharparenright}{\kern0pt}\ {\isacharparenleft}{\kern0pt}\isaconst{case{\isacharunderscore}{\kern0pt}nat}\ \isavar{x}\ \isavar{{\isasymsigma}}{\isacharparenright}{\kern0pt}\ \isavar{a}{\isacharsemicolon}{\kern0pt}\ \isavar{{\isasymDelta}}\ {\isasymturnstile}\ \isafree{sS}\ \isavar{x}{\isasymrbrakk}\ {\isasymLongrightarrow}\ \isavar{{\isasymDelta}}\ {\isasymturnstile}\ \isaconst{gtg{\isacharunderscore}{\kern0pt}R}\ \isavar{K}\ \isavar{{\isasymsigma}}\ {\isacharparenleft}{\kern0pt}\isactrlbold {\isasymnot}\isaconst{trm{\isacharunderscore}{\kern0pt}all{\isacharunderscore}{\kern0pt}prim{\isachardot}{\kern0pt}trmAll}\ {\isadigit{1}}{\isadigit{1}}\ {\isacharparenleft}{\kern0pt}\isactrlbold {\isasymnot}\isavar{a}{\isacharparenright}{\kern0pt}{\isacharparenright}{\kern0pt}}%
}%
\SNIP{Hybrids-Paper-Statements:thm:gtg-R-gzth-0}{%
\isakeywordONE{thm}\isamarkupfalse%
\ gtg{\isacharunderscore}{\kern0pt}R{\isacharunderscore}{\kern0pt}gzth%
\isanewline%
}%
\SNIP{Hybrids-Paper-Statements:thm:gtg-R-gzth-1}{%
\isa{{\isasymlbrakk}\isaconst{zf{\isacharunderscore}{\kern0pt}syntax{\isachardot}{\kern0pt}zz{\isacharunderscore}{\kern0pt}zwf}\ {\isasymlbrace}\isaconst{roNot}{\isasymrbrace}\ {\isasymlbrace}\isaconst{roOr}{\isasymrbrace}\ {\isasymlbrace}\isaconst{roEq}{\isasymrbrace}\ {\isadigit{1}}{\isadigit{0}}\ {\isadigit{1}}{\isadigit{1}}\ \isavar{{\isasymphi}}{\isacharsemicolon}{\kern0pt}\ \isavar{dx}\ {\isacharless}{\kern0pt}\ {\isadigit{4}}{\isacharsemicolon}{\kern0pt}\ \isavar{dy}\ {\isacharless}{\kern0pt}\ {\isadigit{4}}{\isasymrbrakk}\ {\isasymLongrightarrow}\ \isaconst{gtg{\isacharunderscore}{\kern0pt}R}\ {\isacharparenleft}{\kern0pt}\isaconst{Suc}\ {\isacharparenleft}{\kern0pt}\isaconst{Suc}\ {\isacharparenleft}{\kern0pt}\isaconst{Suc}\ {\isacharparenleft}{\kern0pt}\isaconst{Suc}\ \isavar{K}{\isacharparenright}{\kern0pt}{\isacharparenright}{\kern0pt}{\isacharparenright}{\kern0pt}{\isacharparenright}{\kern0pt}\ {\isacharparenleft}{\kern0pt}\isaconst{case{\isacharunderscore}{\kern0pt}nat}\ \isavar{a}\ {\isacharparenleft}{\kern0pt}\isaconst{case{\isacharunderscore}{\kern0pt}nat}\ \isavar{b}\ {\isacharparenleft}{\kern0pt}\isaconst{case{\isacharunderscore}{\kern0pt}nat}\ \isavar{c}\ {\isacharparenleft}{\kern0pt}\isaconst{case{\isacharunderscore}{\kern0pt}nat}\ \isavar{d}\ \isavar{{\isasymsigma}}{\isacharparenright}{\kern0pt}{\isacharparenright}{\kern0pt}{\isacharparenright}{\kern0pt}{\isacharparenright}{\kern0pt}\ {\isacharparenleft}{\kern0pt}\isaconst{gzth}\ \isavar{dx}\ \isavar{dy}\ {\isasymdownharpoonleft}\ \isavar{{\isasymphi}}{\isacharparenright}{\kern0pt}\ {\isacharequal}{\kern0pt}\ \isaconst{gtg{\isacharunderscore}{\kern0pt}R}\ {\isacharparenleft}{\kern0pt}\isaconst{Suc}\ {\isacharparenleft}{\kern0pt}\isaconst{Suc}\ \isavar{K}{\isacharparenright}{\kern0pt}{\isacharparenright}{\kern0pt}\ {\isacharparenleft}{\kern0pt}\isaconst{case{\isacharunderscore}{\kern0pt}nat}\ {\isacharparenleft}{\kern0pt}case\ \isavar{dx}\ of\ {\isadigit{0}}\ {\isasymRightarrow}\ \isavar{a}\ {\isacharbar}{\kern0pt}\ \isaconst{Suc}\ {\isadigit{0}}\ {\isasymRightarrow}\ \isavar{b}\ {\isacharbar}{\kern0pt}\ \isaconst{Suc}\ {\isacharparenleft}{\kern0pt}\isaconst{Suc}\ {\isadigit{0}}{\isacharparenright}{\kern0pt}\ {\isasymRightarrow}\ \isavar{c}\ {\isacharbar}{\kern0pt}\ \isaconst{Suc}\ {\isacharparenleft}{\kern0pt}\isaconst{Suc}\ {\isacharparenleft}{\kern0pt}\isaconst{Suc}\ {\isadigit{0}}{\isacharparenright}{\kern0pt}{\isacharparenright}{\kern0pt}\ {\isasymRightarrow}\ \isavar{d}\ {\isacharbar}{\kern0pt}\ \isaconst{Suc}\ {\isacharparenleft}{\kern0pt}\isaconst{Suc}\ {\isacharparenleft}{\kern0pt}\isaconst{Suc}\ {\isacharparenleft}{\kern0pt}\isaconst{Suc}\ \isabound{xa}{\isacharparenright}{\kern0pt}{\isacharparenright}{\kern0pt}{\isacharparenright}{\kern0pt}\ {\isasymRightarrow}\ \isavar{{\isasymsigma}}\ \isabound{xa}{\isacharparenright}{\kern0pt}\ {\isacharparenleft}{\kern0pt}\isaconst{case{\isacharunderscore}{\kern0pt}nat}\ {\isacharparenleft}{\kern0pt}case\ \isavar{dy}\ of\ {\isadigit{0}}\ {\isasymRightarrow}\ \isavar{a}\ {\isacharbar}{\kern0pt}\ \isaconst{Suc}\ {\isadigit{0}}\ {\isasymRightarrow}\ \isavar{b}\ {\isacharbar}{\kern0pt}\ \isaconst{Suc}\ {\isacharparenleft}{\kern0pt}\isaconst{Suc}\ {\isadigit{0}}{\isacharparenright}{\kern0pt}\ {\isasymRightarrow}\ \isavar{c}\ {\isacharbar}{\kern0pt}\ \isaconst{Suc}\ {\isacharparenleft}{\kern0pt}\isaconst{Suc}\ {\isacharparenleft}{\kern0pt}\isaconst{Suc}\ {\isadigit{0}}{\isacharparenright}{\kern0pt}{\isacharparenright}{\kern0pt}\ {\isasymRightarrow}\ \isavar{d}\ {\isacharbar}{\kern0pt}\ \isaconst{Suc}\ {\isacharparenleft}{\kern0pt}\isaconst{Suc}\ {\isacharparenleft}{\kern0pt}\isaconst{Suc}\ {\isacharparenleft}{\kern0pt}\isaconst{Suc}\ \isabound{xa}{\isacharparenright}{\kern0pt}{\isacharparenright}{\kern0pt}{\isacharparenright}{\kern0pt}\ {\isasymRightarrow}\ \isavar{{\isasymsigma}}\ \isabound{xa}{\isacharparenright}{\kern0pt}\ \isavar{{\isasymsigma}}{\isacharparenright}{\kern0pt}{\isacharparenright}{\kern0pt}\ \isavar{{\isasymphi}}}%
}%
\SNIP{Hybrids-Paper-Statements:thm:gtg-R-leib1-0}{%
\isakeywordONE{thm}\isamarkupfalse%
\ gtg{\isacharunderscore}{\kern0pt}R{\isacharunderscore}{\kern0pt}leib{\isadigit{1}}%
\isanewline%
}%
\SNIP{Hybrids-Paper-Statements:thm:gtg-R-leib1-1}{%
\isa{{\isasymlbrakk}\isavar{{\isasymDelta}}\ {\isasymturnstile}\ \isafree{sEq}\ \isavar{x}\ \isavar{x{\isacharprime}{\kern0pt}}{\isacharsemicolon}{\kern0pt}\ \isavar{{\isasymDelta}}\ {\isasymturnstile}\ \isaconst{gtg{\isacharunderscore}{\kern0pt}R}\ \isavar{K}\ {\isacharparenleft}{\kern0pt}\isaconst{case{\isacharunderscore}{\kern0pt}nat}\ \isavar{x}\ \isavar{{\isasymsigma}}{\isacharparenright}{\kern0pt}\ \isavar{{\isasymphi}}{\isacharsemicolon}{\kern0pt}\ {\isasymAnd}\isabound{i}{\isachardot}{\kern0pt}\ \isafree{W}\ {\isacharparenleft}{\kern0pt}\isavar{{\isasymsigma}}\ \isabound{i}{\isacharparenright}{\kern0pt}{\isasymrbrakk}\ {\isasymLongrightarrow}\ \isavar{{\isasymDelta}}\ {\isasymturnstile}\ \isaconst{gtg{\isacharunderscore}{\kern0pt}R}\ \isavar{K}\ {\isacharparenleft}{\kern0pt}\isaconst{case{\isacharunderscore}{\kern0pt}nat}\ \isavar{x{\isacharprime}{\kern0pt}}\ \isavar{{\isasymsigma}}{\isacharparenright}{\kern0pt}\ \isavar{{\isasymphi}}}%
}%
\SNIP{Hybrids-Paper-Statements:thm:gtg-R-sw-0}{%
\isakeywordONE{thm}\isamarkupfalse%
\ gtg{\isacharunderscore}{\kern0pt}R{\isacharunderscore}{\kern0pt}sw%
\isanewline%
}%
\SNIP{Hybrids-Paper-Statements:thm:gtg-R-sw-1}{%
\isa{\isaconst{zf{\isacharunderscore}{\kern0pt}syntax{\isachardot}{\kern0pt}zz{\isacharunderscore}{\kern0pt}zwf}\ {\isasymlbrace}\isaconst{roNot}{\isasymrbrace}\ {\isasymlbrace}\isaconst{roOr}{\isasymrbrace}\ {\isasymlbrace}\isaconst{roEq}{\isasymrbrace}\ {\isadigit{1}}{\isadigit{0}}\ {\isadigit{1}}{\isadigit{1}}\ \isavar{{\isasymphi}}\ {\isasymLongrightarrow}\ \isaconst{gtg{\isacharunderscore}{\kern0pt}R}\ {\isacharparenleft}{\kern0pt}\isaconst{Suc}\ {\isacharparenleft}{\kern0pt}\isaconst{Suc}\ \isavar{K}{\isacharparenright}{\kern0pt}{\isacharparenright}{\kern0pt}\ {\isacharparenleft}{\kern0pt}\isaconst{case{\isacharunderscore}{\kern0pt}nat}\ \isavar{y}\ {\isacharparenleft}{\kern0pt}\isaconst{case{\isacharunderscore}{\kern0pt}nat}\ \isavar{x}\ \isavar{{\isasymsigma}}{\isacharparenright}{\kern0pt}{\isacharparenright}{\kern0pt}\ {\isacharparenleft}{\kern0pt}\isaconst{gzsw}\ {\isasymdownharpoonleft}\ \isavar{{\isasymphi}}{\isacharparenright}{\kern0pt}\ {\isacharequal}{\kern0pt}\ \isaconst{gtg{\isacharunderscore}{\kern0pt}R}\ {\isacharparenleft}{\kern0pt}\isaconst{Suc}\ {\isacharparenleft}{\kern0pt}\isaconst{Suc}\ \isavar{K}{\isacharparenright}{\kern0pt}{\isacharparenright}{\kern0pt}\ {\isacharparenleft}{\kern0pt}\isaconst{case{\isacharunderscore}{\kern0pt}nat}\ \isavar{x}\ {\isacharparenleft}{\kern0pt}\isaconst{case{\isacharunderscore}{\kern0pt}nat}\ \isavar{y}\ \isavar{{\isasymsigma}}{\isacharparenright}{\kern0pt}{\isacharparenright}{\kern0pt}\ \isavar{{\isasymphi}}}%
}%
\SNIP{Hybrids-Paper-Statements:thm:gtg-R-zopen2-0}{%
\isakeywordONE{thm}\isamarkupfalse%
\ gtg{\isacharunderscore}{\kern0pt}R{\isacharunderscore}{\kern0pt}zopen{\isadigit{2}}%
\isanewline%
}%
\SNIP{Hybrids-Paper-Statements:thm:gtg-R-zopen2-1}{%
\isa{{\isasymlbrakk}\isaconst{zf{\isacharunderscore}{\kern0pt}syntax{\isachardot}{\kern0pt}zz{\isacharunderscore}{\kern0pt}zwf}\ {\isasymlbrace}\isaconst{roNot}{\isasymrbrace}\ {\isasymlbrace}\isaconst{roOr}{\isasymrbrace}\ {\isasymlbrace}\isaconst{roEq}{\isasymrbrace}\ {\isadigit{1}}{\isadigit{0}}\ {\isadigit{1}}{\isadigit{1}}\ \isavar{{\isasymphi}}{\isacharsemicolon}{\kern0pt}\ \isavar{dx}\ {\isacharless}{\kern0pt}\ {\isadigit{4}}{\isacharsemicolon}{\kern0pt}\ \isavar{dy}\ {\isacharless}{\kern0pt}\ {\isadigit{4}}{\isasymrbrakk}\ {\isasymLongrightarrow}\ \isaconst{gtg{\isacharunderscore}{\kern0pt}R}\ {\isacharparenleft}{\kern0pt}\isaconst{Suc}\ {\isacharparenleft}{\kern0pt}\isaconst{Suc}\ {\isacharparenleft}{\kern0pt}\isaconst{Suc}\ {\isacharparenleft}{\kern0pt}\isaconst{Suc}\ \isavar{K}{\isacharparenright}{\kern0pt}{\isacharparenright}{\kern0pt}{\isacharparenright}{\kern0pt}{\isacharparenright}{\kern0pt}\ {\isacharparenleft}{\kern0pt}\isaconst{case{\isacharunderscore}{\kern0pt}nat}\ \isavar{a}\ {\isacharparenleft}{\kern0pt}\isaconst{case{\isacharunderscore}{\kern0pt}nat}\ \isavar{b}\ {\isacharparenleft}{\kern0pt}\isaconst{case{\isacharunderscore}{\kern0pt}nat}\ \isavar{c}\ {\isacharparenleft}{\kern0pt}\isaconst{case{\isacharunderscore}{\kern0pt}nat}\ \isavar{d}\ \isavar{{\isasymsigma}}{\isacharparenright}{\kern0pt}{\isacharparenright}{\kern0pt}{\isacharparenright}{\kern0pt}{\isacharparenright}{\kern0pt}\ {\isacharparenleft}{\kern0pt}\isaconst{zopen{\isadigit{2}}}\ \isavar{dx}\ \isavar{dy}\ {\isadigit{4}}\ \isavar{{\isasymphi}}{\isacharparenright}{\kern0pt}\ {\isacharequal}{\kern0pt}\ \isaconst{gtg{\isacharunderscore}{\kern0pt}R}\ {\isacharparenleft}{\kern0pt}\isaconst{Suc}\ {\isacharparenleft}{\kern0pt}\isaconst{Suc}\ \isavar{K}{\isacharparenright}{\kern0pt}{\isacharparenright}{\kern0pt}\ {\isacharparenleft}{\kern0pt}\isaconst{case{\isacharunderscore}{\kern0pt}nat}\ {\isacharparenleft}{\kern0pt}case\ \isavar{dx}\ of\ {\isadigit{0}}\ {\isasymRightarrow}\ \isavar{a}\ {\isacharbar}{\kern0pt}\ \isaconst{Suc}\ {\isadigit{0}}\ {\isasymRightarrow}\ \isavar{b}\ {\isacharbar}{\kern0pt}\ \isaconst{Suc}\ {\isacharparenleft}{\kern0pt}\isaconst{Suc}\ {\isadigit{0}}{\isacharparenright}{\kern0pt}\ {\isasymRightarrow}\ \isavar{c}\ {\isacharbar}{\kern0pt}\ \isaconst{Suc}\ {\isacharparenleft}{\kern0pt}\isaconst{Suc}\ {\isacharparenleft}{\kern0pt}\isaconst{Suc}\ {\isadigit{0}}{\isacharparenright}{\kern0pt}{\isacharparenright}{\kern0pt}\ {\isasymRightarrow}\ \isavar{d}\ {\isacharbar}{\kern0pt}\ \isaconst{Suc}\ {\isacharparenleft}{\kern0pt}\isaconst{Suc}\ {\isacharparenleft}{\kern0pt}\isaconst{Suc}\ {\isacharparenleft}{\kern0pt}\isaconst{Suc}\ \isabound{xa}{\isacharparenright}{\kern0pt}{\isacharparenright}{\kern0pt}{\isacharparenright}{\kern0pt}\ {\isasymRightarrow}\ \isavar{{\isasymsigma}}\ \isabound{xa}{\isacharparenright}{\kern0pt}\ {\isacharparenleft}{\kern0pt}\isaconst{case{\isacharunderscore}{\kern0pt}nat}\ {\isacharparenleft}{\kern0pt}case\ \isavar{dy}\ of\ {\isadigit{0}}\ {\isasymRightarrow}\ \isavar{a}\ {\isacharbar}{\kern0pt}\ \isaconst{Suc}\ {\isadigit{0}}\ {\isasymRightarrow}\ \isavar{b}\ {\isacharbar}{\kern0pt}\ \isaconst{Suc}\ {\isacharparenleft}{\kern0pt}\isaconst{Suc}\ {\isadigit{0}}{\isacharparenright}{\kern0pt}\ {\isasymRightarrow}\ \isavar{c}\ {\isacharbar}{\kern0pt}\ \isaconst{Suc}\ {\isacharparenleft}{\kern0pt}\isaconst{Suc}\ {\isacharparenleft}{\kern0pt}\isaconst{Suc}\ {\isadigit{0}}{\isacharparenright}{\kern0pt}{\isacharparenright}{\kern0pt}\ {\isasymRightarrow}\ \isavar{d}\ {\isacharbar}{\kern0pt}\ \isaconst{Suc}\ {\isacharparenleft}{\kern0pt}\isaconst{Suc}\ {\isacharparenleft}{\kern0pt}\isaconst{Suc}\ {\isacharparenleft}{\kern0pt}\isaconst{Suc}\ \isabound{xa}{\isacharparenright}{\kern0pt}{\isacharparenright}{\kern0pt}{\isacharparenright}{\kern0pt}\ {\isasymRightarrow}\ \isavar{{\isasymsigma}}\ \isabound{xa}{\isacharparenright}{\kern0pt}\ \isavar{{\isasymsigma}}{\isacharparenright}{\kern0pt}{\isacharparenright}{\kern0pt}\ \isavar{{\isasymphi}}}%
}%
\SNIP{Hybrids-Paper-Statements:thm:gtg-T-top-0}{%
\isakeywordONE{thm}\isamarkupfalse%
\ gtg{\isacharunderscore}{\kern0pt}T{\isacharunderscore}{\kern0pt}top%
\isanewline%
}%
\SNIP{Hybrids-Paper-Statements:thm:gtg-T-top-1}{%
\isa{{\isasymlbrakk}\isaconst{wfcW}\ \isafree{W}\ \isavar{{\isasymGamma}}{\isacharsemicolon}{\kern0pt}\ \isavar{{\isasymGamma}}\ {\isasymturnstile}\ \isaconst{gtg{\isacharunderscore}{\kern0pt}T}\ {\isacharparenleft}{\kern0pt}\isaconst{Suc}\ \isavar{k}{\isacharparenright}{\kern0pt}{\isacharsemicolon}{\kern0pt}\ {\isasymAnd}\isabound{{\isasymDelta}}\ \isabound{V}{\isachardot}{\kern0pt}\ {\isasymlbrakk}\isaconst{wfcW}\ \isafree{W}\ \isabound{{\isasymDelta}}{\isacharsemicolon}{\kern0pt}\ {\isasymAnd}\isabound{{\isasymphi}}{\isachardot}{\kern0pt}\ \isavar{{\isasymGamma}}\ {\isasymturnstile}\ \isabound{{\isasymphi}}\ {\isasymLongrightarrow}\ \isabound{{\isasymDelta}}\ {\isasymturnstile}\ \isabound{{\isasymphi}}{\isacharsemicolon}{\kern0pt}\ \isabound{{\isasymDelta}}\ {\isasymturnstile}\ \isafree{sS}\ \isabound{V}{\isacharsemicolon}{\kern0pt}\ \isabound{{\isasymDelta}}\ {\isasymturnstile}\ \isaconst{gml{\isacharunderscore}{\kern0pt}Univ{\isadigit{0}}}\ \isabound{V}{\isacharsemicolon}{\kern0pt}\ \isabound{{\isasymDelta}}\ {\isasymturnstile}\ \isaconst{gtg{\isacharunderscore}{\kern0pt}R}\ {\isadigit{0}}\ {\isacharparenleft}{\kern0pt}{\isasymlambda}{\isacharunderscore}{\kern0pt}{\isachardot}{\kern0pt}\ \isabound{V}{\isacharparenright}{\kern0pt}\ {\isacharparenleft}{\kern0pt}\isaconst{gtg{\isacharunderscore}{\kern0pt}cT}\ \isavar{k}{\isacharparenright}{\kern0pt}{\isasymrbrakk}\ {\isasymLongrightarrow}\ \isabound{{\isasymDelta}}\ {\isasymturnstile}\ \isavar{G}{\isasymrbrakk}\ {\isasymLongrightarrow}\ \isavar{{\isasymGamma}}\ {\isasymturnstile}\ \isavar{G}}%
}%
\SNIP{Hybrids-Paper-Statements:thm:gtg-chain-mem-0}{%
\isakeywordONE{thm}\isamarkupfalse%
\ gtg{\isacharunderscore}{\kern0pt}chain{\isacharunderscore}{\kern0pt}mem%
\isanewline%
}%
\SNIP{Hybrids-Paper-Statements:thm:gtg-chain-mem-1}{%
\isa{{\isasymlbrakk}{\isasymforall}\isabound{i}{\isasymle}\isavar{k}{\isachardot}{\kern0pt}\ \isavar{{\isasymDelta}}\ {\isasymturnstile}\ \isafree{sS}\ {\isacharparenleft}{\kern0pt}\isavar{U}\ \isabound{i}{\isacharparenright}{\kern0pt}{\isacharsemicolon}{\kern0pt}\ {\isasymforall}\isabound{i}{\isasymle}\isavar{k}{\isachardot}{\kern0pt}\ \isavar{{\isasymDelta}}\ {\isasymturnstile}\ \isaconst{gml{\isacharunderscore}{\kern0pt}Univ{\isadigit{0}}}\ {\isacharparenleft}{\kern0pt}\isavar{U}\ \isabound{i}{\isacharparenright}{\kern0pt}{\isacharsemicolon}{\kern0pt}\ {\isasymforall}\isabound{i}{\isacharless}{\kern0pt}\isavar{k}{\isachardot}{\kern0pt}\ \isavar{{\isasymDelta}}\ {\isasymturnstile}\ \isafree{sMem}\ {\isacharparenleft}{\kern0pt}\isavar{U}\ \isabound{i}{\isacharparenright}{\kern0pt}\ {\isacharparenleft}{\kern0pt}\isavar{U}\ {\isacharparenleft}{\kern0pt}\isaconst{Suc}\ \isabound{i}{\isacharparenright}{\kern0pt}{\isacharparenright}{\kern0pt}{\isacharsemicolon}{\kern0pt}\ \isavar{i}\ {\isacharless}{\kern0pt}\ \isavar{j}{\isacharsemicolon}{\kern0pt}\ \isavar{j}\ {\isasymle}\ \isavar{k}{\isasymrbrakk}\ {\isasymLongrightarrow}\ \isavar{{\isasymDelta}}\ {\isasymturnstile}\ \isafree{sMem}\ {\isacharparenleft}{\kern0pt}\isavar{U}\ \isavar{i}{\isacharparenright}{\kern0pt}\ {\isacharparenleft}{\kern0pt}\isavar{U}\ \isavar{j}{\isacharparenright}{\kern0pt}}%
}%
\SNIP{Hybrids-Paper-Statements:thm:gtg-inf-of-Univ0-0}{%
\isakeywordONE{thm}\isamarkupfalse%
\ gtg{\isacharunderscore}{\kern0pt}inf{\isacharunderscore}{\kern0pt}of{\isacharunderscore}{\kern0pt}Univ{\isadigit{0}}%
\isanewline%
}%
\SNIP{Hybrids-Paper-Statements:thm:gtg-inf-of-Univ0-1}{%
\isa{{\isasymlbrakk}\isaconst{wfcW}\ \isafree{W}\ \isavar{{\isasymDelta}}{\isacharsemicolon}{\kern0pt}\ \isavar{{\isasymDelta}}\ {\isasymturnstile}\ \isafree{sS}\ \isavar{u}{\isacharsemicolon}{\kern0pt}\ \isavar{{\isasymDelta}}\ {\isasymturnstile}\ \isaconst{gml{\isacharunderscore}{\kern0pt}Univ{\isadigit{0}}}\ \isavar{u}{\isasymrbrakk}\ {\isasymLongrightarrow}\ \isavar{{\isasymDelta}}\ {\isasymturnstile}\ \isaconst{gz{\isacharunderscore}{\kern0pt}tr}\ {\isacharparenleft}{\kern0pt}\isaconst{zf{\isacharunderscore}{\kern0pt}syntax{\isachardot}{\kern0pt}zf{\isacharunderscore}{\kern0pt}inf}\ {\isasymlbrace}\isaconst{roNot}{\isasymrbrace}\ {\isasymlbrace}\isaconst{roOr}{\isasymrbrace}\ {\isasymlbrace}\isaconst{roEq}{\isasymrbrace}\ {\isadigit{1}}{\isadigit{0}}\ {\isadigit{1}}{\isadigit{1}}{\isacharparenright}{\kern0pt}}%
}%
\SNIP{Hybrids-Paper-Statements:thm:gtg-pure-A-0}{%
\isakeywordONE{thm}\isamarkupfalse%
\ gtg{\isacharunderscore}{\kern0pt}pure{\isacharunderscore}{\kern0pt}A%
\isanewline%
}%
\SNIP{Hybrids-Paper-Statements:thm:gtg-pure-A-1}{%
\isa{\isaconst{pure{\isacharunderscore}{\kern0pt}fm}\ {\isadigit{0}}\ \isaconst{gtg{\isacharunderscore}{\kern0pt}A}}%
}%
\SNIP{Hybrids-Paper-Statements:thm:gtg-pure-T-0}{%
\isakeywordONE{thm}\isamarkupfalse%
\ gtg{\isacharunderscore}{\kern0pt}pure{\isacharunderscore}{\kern0pt}T%
\isanewline%
}%
\SNIP{Hybrids-Paper-Statements:thm:gtg-pure-T-1}{%
\isa{\isaconst{pure{\isacharunderscore}{\kern0pt}fm}\ {\isadigit{0}}\ {\isacharparenleft}{\kern0pt}\isaconst{gtg{\isacharunderscore}{\kern0pt}T}\ \isavar{k}{\isacharparenright}{\kern0pt}}%
}%
\SNIP{Hybrids-Paper-Statements:thm:gtg-rel-ext-0}{%
\isakeywordONE{thm}\isamarkupfalse%
\ gtg{\isacharunderscore}{\kern0pt}rel{\isacharunderscore}{\kern0pt}ext%
\isanewline%
}%
\SNIP{Hybrids-Paper-Statements:thm:gtg-rel-ext-1}{%
\isa{{\isasymlbrakk}\isaconst{wfcW}\ \isafree{W}\ \isavar{{\isasymDelta}}{\isacharsemicolon}{\kern0pt}\ {\isasymAnd}\isabound{i}{\isachardot}{\kern0pt}\ \isavar{{\isasymDelta}}\ {\isasymturnstile}\ \isafree{sS}\ {\isacharparenleft}{\kern0pt}\isavar{{\isasymsigma}}\ \isabound{i}{\isacharparenright}{\kern0pt}{\isacharsemicolon}{\kern0pt}\ \isavar{{\isasymsigma}}\ \isavar{K}\ {\isacharequal}{\kern0pt}\ \isavar{U}{\isacharsemicolon}{\kern0pt}\ \isavar{{\isasymDelta}}\ {\isasymturnstile}\ \isaconst{gml{\isacharunderscore}{\kern0pt}Univ{\isadigit{0}}}\ \isavar{U}{\isasymrbrakk}\ {\isasymLongrightarrow}\ \isavar{{\isasymDelta}}\ {\isasymturnstile}\ \isaconst{gtg{\isacharunderscore}{\kern0pt}R}\ \isavar{K}\ \isavar{{\isasymsigma}}\ {\isacharparenleft}{\kern0pt}\isaconst{zf{\isacharunderscore}{\kern0pt}syntax{\isachardot}{\kern0pt}zf{\isacharunderscore}{\kern0pt}ext}\ {\isasymlbrace}\isaconst{roNot}{\isasymrbrace}\ {\isasymlbrace}\isaconst{roOr}{\isasymrbrace}\ {\isasymlbrace}\isaconst{roEq}{\isasymrbrace}\ {\isadigit{1}}{\isadigit{0}}\ {\isadigit{1}}{\isadigit{1}}{\isacharparenright}{\kern0pt}}%
}%
\SNIP{Hybrids-Paper-Statements:thm:gtg-rel-inf-0}{%
\isakeywordONE{thm}\isamarkupfalse%
\ gtg{\isacharunderscore}{\kern0pt}rel{\isacharunderscore}{\kern0pt}inf%
\isanewline%
}%
\SNIP{Hybrids-Paper-Statements:thm:gtg-rel-inf-1}{%
\isa{{\isasymlbrakk}\isaconst{wfcW}\ \isafree{W}\ \isavar{{\isasymDelta}}{\isacharsemicolon}{\kern0pt}\ {\isasymAnd}\isabound{i}{\isachardot}{\kern0pt}\ \isavar{{\isasymDelta}}\ {\isasymturnstile}\ \isafree{sS}\ {\isacharparenleft}{\kern0pt}\isavar{{\isasymsigma}}\ \isabound{i}{\isacharparenright}{\kern0pt}{\isacharsemicolon}{\kern0pt}\ \isavar{{\isasymsigma}}\ \isavar{K}\ {\isacharequal}{\kern0pt}\ \isavar{U}{\isacharsemicolon}{\kern0pt}\ \isavar{{\isasymDelta}}\ {\isasymturnstile}\ \isaconst{gml{\isacharunderscore}{\kern0pt}Univ{\isadigit{0}}}\ \isavar{U}{\isasymrbrakk}\ {\isasymLongrightarrow}\ \isavar{{\isasymDelta}}\ {\isasymturnstile}\ \isaconst{gtg{\isacharunderscore}{\kern0pt}R}\ \isavar{K}\ \isavar{{\isasymsigma}}\ {\isacharparenleft}{\kern0pt}\isaconst{zf{\isacharunderscore}{\kern0pt}syntax{\isachardot}{\kern0pt}zf{\isacharunderscore}{\kern0pt}inf}\ {\isasymlbrace}\isaconst{roNot}{\isasymrbrace}\ {\isasymlbrace}\isaconst{roOr}{\isasymrbrace}\ {\isasymlbrace}\isaconst{roEq}{\isasymrbrace}\ {\isadigit{1}}{\isadigit{0}}\ {\isadigit{1}}{\isadigit{1}}{\isacharparenright}{\kern0pt}}%
}%
\SNIP{Hybrids-Paper-Statements:thm:gtg-rel-pair-0}{%
\isakeywordONE{thm}\isamarkupfalse%
\ gtg{\isacharunderscore}{\kern0pt}rel{\isacharunderscore}{\kern0pt}pair%
\isanewline%
}%
\SNIP{Hybrids-Paper-Statements:thm:gtg-rel-pair-1}{%
\isa{{\isasymlbrakk}\isaconst{wfcW}\ \isafree{W}\ \isavar{{\isasymDelta}}{\isacharsemicolon}{\kern0pt}\ {\isasymAnd}\isabound{i}{\isachardot}{\kern0pt}\ \isavar{{\isasymDelta}}\ {\isasymturnstile}\ \isafree{sS}\ {\isacharparenleft}{\kern0pt}\isavar{{\isasymsigma}}\ \isabound{i}{\isacharparenright}{\kern0pt}{\isacharsemicolon}{\kern0pt}\ \isavar{{\isasymsigma}}\ \isavar{K}\ {\isacharequal}{\kern0pt}\ \isavar{U}{\isacharsemicolon}{\kern0pt}\ \isavar{{\isasymDelta}}\ {\isasymturnstile}\ \isaconst{gml{\isacharunderscore}{\kern0pt}Univ{\isadigit{0}}}\ \isavar{U}{\isasymrbrakk}\ {\isasymLongrightarrow}\ \isavar{{\isasymDelta}}\ {\isasymturnstile}\ \isaconst{gtg{\isacharunderscore}{\kern0pt}R}\ \isavar{K}\ \isavar{{\isasymsigma}}\ {\isacharparenleft}{\kern0pt}\isaconst{zf{\isacharunderscore}{\kern0pt}syntax{\isachardot}{\kern0pt}zf{\isacharunderscore}{\kern0pt}pair}\ {\isasymlbrace}\isaconst{roNot}{\isasymrbrace}\ {\isasymlbrace}\isaconst{roOr}{\isasymrbrace}\ {\isasymlbrace}\isaconst{roEq}{\isasymrbrace}\ {\isadigit{1}}{\isadigit{0}}\ {\isadigit{1}}{\isadigit{1}}{\isacharparenright}{\kern0pt}}%
}%
\SNIP{Hybrids-Paper-Statements:thm:gtg-rel-pow-0}{%
\isakeywordONE{thm}\isamarkupfalse%
\ gtg{\isacharunderscore}{\kern0pt}rel{\isacharunderscore}{\kern0pt}pow%
\isanewline%
}%
\SNIP{Hybrids-Paper-Statements:thm:gtg-rel-pow-1}{%
\isa{{\isasymlbrakk}\isaconst{wfcW}\ \isafree{W}\ \isavar{{\isasymDelta}}{\isacharsemicolon}{\kern0pt}\ {\isasymAnd}\isabound{i}{\isachardot}{\kern0pt}\ \isavar{{\isasymDelta}}\ {\isasymturnstile}\ \isafree{sS}\ {\isacharparenleft}{\kern0pt}\isavar{{\isasymsigma}}\ \isabound{i}{\isacharparenright}{\kern0pt}{\isacharsemicolon}{\kern0pt}\ \isavar{{\isasymsigma}}\ \isavar{K}\ {\isacharequal}{\kern0pt}\ \isavar{U}{\isacharsemicolon}{\kern0pt}\ \isavar{{\isasymDelta}}\ {\isasymturnstile}\ \isaconst{gml{\isacharunderscore}{\kern0pt}Univ{\isadigit{0}}}\ \isavar{U}{\isasymrbrakk}\ {\isasymLongrightarrow}\ \isavar{{\isasymDelta}}\ {\isasymturnstile}\ \isaconst{gtg{\isacharunderscore}{\kern0pt}R}\ \isavar{K}\ \isavar{{\isasymsigma}}\ {\isacharparenleft}{\kern0pt}\isaconst{zf{\isacharunderscore}{\kern0pt}syntax{\isachardot}{\kern0pt}zf{\isacharunderscore}{\kern0pt}pow}\ {\isasymlbrace}\isaconst{roNot}{\isasymrbrace}\ {\isasymlbrace}\isaconst{roOr}{\isasymrbrace}\ {\isadigit{1}}{\isadigit{0}}\ {\isadigit{1}}{\isadigit{1}}{\isacharparenright}{\kern0pt}}%
}%
\SNIP{Hybrids-Paper-Statements:thm:gtg-rel-sep-0}{%
\isakeywordONE{thm}\isamarkupfalse%
\ gtg{\isacharunderscore}{\kern0pt}rel{\isacharunderscore}{\kern0pt}sep%
\isanewline%
}%
\SNIP{Hybrids-Paper-Statements:thm:gtg-rel-sep-1}{%
\isa{{\isasymlbrakk}\isaconst{zf{\isacharunderscore}{\kern0pt}syntax{\isachardot}{\kern0pt}zz{\isacharunderscore}{\kern0pt}zwf}\ {\isasymlbrace}\isaconst{roNot}{\isasymrbrace}\ {\isasymlbrace}\isaconst{roOr}{\isasymrbrace}\ {\isasymlbrace}\isaconst{roEq}{\isasymrbrace}\ {\isadigit{1}}{\isadigit{0}}\ {\isadigit{1}}{\isadigit{1}}\ \isavar{{\isasymphi}}{\isacharsemicolon}{\kern0pt}\ \isaconst{wfcW}\ \isafree{W}\ \isavar{{\isasymDelta}}{\isacharsemicolon}{\kern0pt}\ {\isasymAnd}\isabound{i}{\isachardot}{\kern0pt}\ \isavar{{\isasymDelta}}\ {\isasymturnstile}\ \isafree{sS}\ {\isacharparenleft}{\kern0pt}\isavar{{\isasymsigma}}\ \isabound{i}{\isacharparenright}{\kern0pt}{\isacharsemicolon}{\kern0pt}\ \isavar{{\isasymsigma}}\ \isavar{K}\ {\isacharequal}{\kern0pt}\ \isavar{U}{\isacharsemicolon}{\kern0pt}\ \isavar{{\isasymDelta}}\ {\isasymturnstile}\ \isaconst{gml{\isacharunderscore}{\kern0pt}Univ{\isadigit{0}}}\ \isavar{U}{\isasymrbrakk}\ {\isasymLongrightarrow}\ \isavar{{\isasymDelta}}\ {\isasymturnstile}\ \isaconst{gtg{\isacharunderscore}{\kern0pt}R}\ \isavar{K}\ \isavar{{\isasymsigma}}\ {\isacharparenleft}{\kern0pt}\isaconst{zf{\isacharunderscore}{\kern0pt}syntax{\isachardot}{\kern0pt}zf{\isacharunderscore}{\kern0pt}sep}\ {\isasymlbrace}\isaconst{roNot}{\isasymrbrace}\ {\isasymlbrace}\isaconst{roOr}{\isasymrbrace}\ {\isadigit{1}}{\isadigit{0}}\ {\isadigit{1}}{\isadigit{1}}\ \isavar{{\isasymphi}}{\isacharparenright}{\kern0pt}}%
}%
\SNIP{Hybrids-Paper-Statements:thm:gtg-rel-union-0}{%
\isakeywordONE{thm}\isamarkupfalse%
\ gtg{\isacharunderscore}{\kern0pt}rel{\isacharunderscore}{\kern0pt}union%
\isanewline%
}%
\SNIP{Hybrids-Paper-Statements:thm:gtg-rel-union-1}{%
\isa{{\isasymlbrakk}\isaconst{wfcW}\ \isafree{W}\ \isavar{{\isasymDelta}}{\isacharsemicolon}{\kern0pt}\ {\isasymAnd}\isabound{i}{\isachardot}{\kern0pt}\ \isavar{{\isasymDelta}}\ {\isasymturnstile}\ \isafree{sS}\ {\isacharparenleft}{\kern0pt}\isavar{{\isasymsigma}}\ \isabound{i}{\isacharparenright}{\kern0pt}{\isacharsemicolon}{\kern0pt}\ \isavar{{\isasymsigma}}\ \isavar{K}\ {\isacharequal}{\kern0pt}\ \isavar{U}{\isacharsemicolon}{\kern0pt}\ \isavar{{\isasymDelta}}\ {\isasymturnstile}\ \isaconst{gml{\isacharunderscore}{\kern0pt}Univ{\isadigit{0}}}\ \isavar{U}{\isasymrbrakk}\ {\isasymLongrightarrow}\ \isavar{{\isasymDelta}}\ {\isasymturnstile}\ \isaconst{gtg{\isacharunderscore}{\kern0pt}R}\ \isavar{K}\ \isavar{{\isasymsigma}}\ {\isacharparenleft}{\kern0pt}\isaconst{zf{\isacharunderscore}{\kern0pt}syntax{\isachardot}{\kern0pt}zf{\isacharunderscore}{\kern0pt}union}\ {\isasymlbrace}\isaconst{roNot}{\isasymrbrace}\ {\isasymlbrace}\isaconst{roOr}{\isasymrbrace}\ {\isadigit{1}}{\isadigit{0}}\ {\isadigit{1}}{\isadigit{1}}{\isacharparenright}{\kern0pt}}%
}%
\SNIP{Hybrids-Paper-Statements:thm:gtg-zd0-abs-0}{%
\isakeywordONE{thm}\isamarkupfalse%
\ gtg{\isacharunderscore}{\kern0pt}zd{\isadigit{0}}{\isacharunderscore}{\kern0pt}abs%
\isanewline%
}%
\SNIP{Hybrids-Paper-Statements:thm:gtg-zd0-abs-1}{%
\isa{{\isasymlbrakk}\isaconst{gtg{\isacharunderscore}{\kern0pt}zd{\isadigit{0}}}\ \isavar{{\isasymphi}}{\isacharsemicolon}{\kern0pt}\ \isaconst{wfcW}\ \isafree{W}\ \isavar{{\isasymDelta}}{\isacharsemicolon}{\kern0pt}\ \isavar{{\isasymDelta}}\ {\isasymturnstile}\ \isafree{sS}\ {\isacharparenleft}{\kern0pt}\isavar{{\isasymsigma}}\ \isavar{k}{\isacharparenright}{\kern0pt}{\isacharsemicolon}{\kern0pt}\ \isavar{{\isasymDelta}}\ {\isasymturnstile}\ \isaconst{gml{\isacharunderscore}{\kern0pt}uTr}\ {\isacharparenleft}{\kern0pt}\isavar{{\isasymsigma}}\ \isavar{k}{\isacharparenright}{\kern0pt}{\isacharsemicolon}{\kern0pt}\ {\isasymAnd}\isabound{i}{\isachardot}{\kern0pt}\ \isaconst{free}\ \isabound{i}\ \isavar{{\isasymphi}}\ {\isasymLongrightarrow}\ \isavar{{\isasymDelta}}\ {\isasymturnstile}\ \isafree{sMem}\ {\isacharparenleft}{\kern0pt}\isavar{{\isasymsigma}}\ \isabound{i}{\isacharparenright}{\kern0pt}\ {\isacharparenleft}{\kern0pt}\isavar{{\isasymsigma}}\ \isavar{k}{\isacharparenright}{\kern0pt}{\isasymrbrakk}\ {\isasymLongrightarrow}\ {\isacharparenleft}{\kern0pt}\isavar{{\isasymDelta}}\ {\isasymturnstile}\ \isavar{{\isasymsigma}}\ {\isasymdownharpoonleft}\ \isaconst{gz{\isacharunderscore}{\kern0pt}tr}\ \isavar{{\isasymphi}}{\isacharparenright}{\kern0pt}\ {\isacharequal}{\kern0pt}\ {\isacharparenleft}{\kern0pt}\isavar{{\isasymDelta}}\ {\isasymturnstile}\ \isavar{{\isasymsigma}}\ {\isasymdownharpoonleft}\ \isaconst{gz{\isacharunderscore}{\kern0pt}tr}\ {\isacharparenleft}{\kern0pt}\isaconst{gtg{\isacharunderscore}{\kern0pt}rz}\ \isavar{k}\ \isavar{{\isasymphi}}{\isacharparenright}{\kern0pt}{\isacharparenright}{\kern0pt}}%
}%
\SNIP{Hybrids-Paper-Statements:thm:gtg-zd0-dec-0}{%
\isakeywordONE{thm}\isamarkupfalse%
\ gtg{\isacharunderscore}{\kern0pt}zd{\isadigit{0}}{\isacharunderscore}{\kern0pt}dec%
\isanewline%
}%
\SNIP{Hybrids-Paper-Statements:thm:gtg-zd0-dec-1}{%
\isa{{\isasymlbrakk}\isaconst{gtg{\isacharunderscore}{\kern0pt}zd{\isadigit{0}}}\ \isavar{{\isasymphi}}{\isacharsemicolon}{\kern0pt}\ \isaconst{wfcW}\ \isafree{W}\ \isavar{{\isasymDelta}}{\isacharsemicolon}{\kern0pt}\ {\isasymAnd}\isabound{i}{\isachardot}{\kern0pt}\ \isaconst{free}\ \isabound{i}\ \isavar{{\isasymphi}}\ {\isasymLongrightarrow}\ \isavar{{\isasymDelta}}\ {\isasymturnstile}\ \isafree{sS}\ {\isacharparenleft}{\kern0pt}\isavar{{\isasymsigma}}\ \isabound{i}{\isacharparenright}{\kern0pt}{\isasymrbrakk}\ {\isasymLongrightarrow}\ \isavar{{\isasymDelta}}\ {\isasymturnstile}\ \isavar{{\isasymsigma}}\ {\isasymdownharpoonleft}\ \isaconst{gz{\isacharunderscore}{\kern0pt}tr}\ \isavar{{\isasymphi}}\ \isactrlbold B}%
}%
\SNIP{Hybrids-Paper-Statements:context:gml-api-0}{%
\isakeywordONE{context}\isamarkupfalse%
\ gml{\isacharunderscore}{\kern0pt}api%
}%
\SNIP{Hybrids-Paper-Statements:thm:gml-a-app-cong-0}{%
\isakeywordONE{thm}\isamarkupfalse%
\ gml{\isacharunderscore}{\kern0pt}a{\isacharunderscore}{\kern0pt}app{\isacharunderscore}{\kern0pt}cong%
\isanewline%
}%
\SNIP{Hybrids-Paper-Statements:thm:gml-a-app-cong-1}{%
\isa{{\isasymlbrakk}\isavar{{\isasymDelta}}\ {\isasymturnstile}\ \isafree{sEq}\ \isavar{f}\ \isavar{f{\isacharprime}{\kern0pt}}{\isacharsemicolon}{\kern0pt}\ \isavar{{\isasymDelta}}\ {\isasymturnstile}\ \isafree{sEq}\ \isavar{x}\ \isavar{x{\isacharprime}{\kern0pt}}{\isacharsemicolon}{\kern0pt}\ \isavar{{\isasymDelta}}\ {\isasymturnstile}\ \isafree{sS}\ {\isacharparenleft}{\kern0pt}\isafree{gApp}\ \isavar{f}\ \isavar{x}{\isacharparenright}{\kern0pt}{\isasymrbrakk}\ {\isasymLongrightarrow}\ \isavar{{\isasymDelta}}\ {\isasymturnstile}\ \isafree{sEq}\ {\isacharparenleft}{\kern0pt}\isafree{gApp}\ \isavar{f}\ \isavar{x}{\isacharparenright}{\kern0pt}\ {\isacharparenleft}{\kern0pt}\isafree{gApp}\ \isavar{f{\isacharprime}{\kern0pt}}\ \isavar{x{\isacharprime}{\kern0pt}}{\isacharparenright}{\kern0pt}}%
}%
\SNIP{Hybrids-Paper-Statements:thm:gml-a-app-mem-0}{%
\isakeywordONE{thm}\isamarkupfalse%
\ gml{\isacharunderscore}{\kern0pt}a{\isacharunderscore}{\kern0pt}app{\isacharunderscore}{\kern0pt}mem%
\isanewline%
}%
\SNIP{Hybrids-Paper-Statements:thm:gml-a-app-mem-1}{%
\isa{{\isasymlbrakk}\isaconst{wfcW}\ \isafree{W}\ \isavar{{\isasymDelta}}{\isacharsemicolon}{\kern0pt}\ \isavar{{\isasymDelta}}\ {\isasymturnstile}\ \isafree{sS}\ \isavar{a}{\isacharsemicolon}{\kern0pt}\ \isafree{W}\ \isavar{b}{\isacharsemicolon}{\kern0pt}\ {\isasymAnd}\isabound{{\isasymDelta}{\isacharprime}{\kern0pt}}\ \isabound{x}{\isachardot}{\kern0pt}\ {\isasymlbrakk}\isaconst{wfcW}\ \isafree{W}\ \isabound{{\isasymDelta}{\isacharprime}{\kern0pt}}{\isacharsemicolon}{\kern0pt}\ {\isasymAnd}\isabound{{\isasymphi}}{\isachardot}{\kern0pt}\ \isavar{{\isasymDelta}}\ {\isasymturnstile}\ \isabound{{\isasymphi}}\ {\isasymLongrightarrow}\ \isabound{{\isasymDelta}{\isacharprime}{\kern0pt}}\ {\isasymturnstile}\ \isabound{{\isasymphi}}{\isacharsemicolon}{\kern0pt}\ \isabound{{\isasymDelta}{\isacharprime}{\kern0pt}}\ {\isasymturnstile}\ \isafree{sS}\ \isabound{x}{\isacharsemicolon}{\kern0pt}\ \isabound{{\isasymDelta}{\isacharprime}{\kern0pt}}\ {\isasymturnstile}\ \isafree{sMem}\ \isabound{x}\ \isavar{a}{\isasymrbrakk}\ {\isasymLongrightarrow}\ \isabound{{\isasymDelta}{\isacharprime}{\kern0pt}}\ {\isasymturnstile}\ \isafree{sS}\ {\isacharparenleft}{\kern0pt}\isaconst{bsub}\ \isabound{x}\ \isavar{b}{\isacharparenright}{\kern0pt}{\isacharsemicolon}{\kern0pt}\ \isavar{{\isasymDelta}}\ {\isasymturnstile}\ \isafree{sMem}\ \isavar{f}\ {\isacharparenleft}{\kern0pt}\isafree{gPi}\ \isavar{a}\ \isavar{b}{\isacharparenright}{\kern0pt}{\isacharsemicolon}{\kern0pt}\ \isavar{{\isasymDelta}}\ {\isasymturnstile}\ \isafree{sS}\ \isavar{x}{\isacharsemicolon}{\kern0pt}\ \isavar{{\isasymDelta}}\ {\isasymturnstile}\ \isafree{sMem}\ \isavar{x}\ \isavar{a}{\isasymrbrakk}\ {\isasymLongrightarrow}\ \isavar{{\isasymDelta}}\ {\isasymturnstile}\ \isafree{sMem}\ {\isacharparenleft}{\kern0pt}\isafree{gApp}\ \isavar{f}\ \isavar{x}{\isacharparenright}{\kern0pt}\ {\isacharparenleft}{\kern0pt}\isaconst{bsub}\ \isavar{x}\ \isavar{b}{\isacharparenright}{\kern0pt}}%
}%
\SNIP{Hybrids-Paper-Statements:thm:gml-a-beta-eq-0}{%
\isakeywordONE{thm}\isamarkupfalse%
\ gml{\isacharunderscore}{\kern0pt}a{\isacharunderscore}{\kern0pt}beta{\isacharunderscore}{\kern0pt}eq%
\isanewline%
}%
\SNIP{Hybrids-Paper-Statements:thm:gml-a-beta-eq-1}{%
\isa{{\isasymlbrakk}\isaconst{wfcW}\ \isafree{W}\ \isavar{{\isasymDelta}}{\isacharsemicolon}{\kern0pt}\ \isavar{{\isasymDelta}}\ {\isasymturnstile}\ \isafree{sS}\ \isavar{a}{\isacharsemicolon}{\kern0pt}\ \isafree{W}\ \isavar{b}{\isacharsemicolon}{\kern0pt}\ \isafree{W}\ \isavar{t}{\isacharsemicolon}{\kern0pt}\ {\isasymAnd}\isabound{{\isasymDelta}{\isacharprime}{\kern0pt}}\ \isabound{x}{\isachardot}{\kern0pt}\ {\isasymlbrakk}\isaconst{wfcW}\ \isafree{W}\ \isabound{{\isasymDelta}{\isacharprime}{\kern0pt}}{\isacharsemicolon}{\kern0pt}\ {\isasymAnd}\isabound{{\isasymphi}}{\isachardot}{\kern0pt}\ \isavar{{\isasymDelta}}\ {\isasymturnstile}\ \isabound{{\isasymphi}}\ {\isasymLongrightarrow}\ \isabound{{\isasymDelta}{\isacharprime}{\kern0pt}}\ {\isasymturnstile}\ \isabound{{\isasymphi}}{\isacharsemicolon}{\kern0pt}\ \isabound{{\isasymDelta}{\isacharprime}{\kern0pt}}\ {\isasymturnstile}\ \isafree{sS}\ \isabound{x}{\isacharsemicolon}{\kern0pt}\ \isabound{{\isasymDelta}{\isacharprime}{\kern0pt}}\ {\isasymturnstile}\ \isafree{sMem}\ \isabound{x}\ \isavar{a}{\isasymrbrakk}\ {\isasymLongrightarrow}\ \isabound{{\isasymDelta}{\isacharprime}{\kern0pt}}\ {\isasymturnstile}\ \isafree{sS}\ {\isacharparenleft}{\kern0pt}\isaconst{bsub}\ \isabound{x}\ \isavar{b}{\isacharparenright}{\kern0pt}{\isacharsemicolon}{\kern0pt}\ {\isasymAnd}\isabound{{\isasymDelta}{\isacharprime}{\kern0pt}}\ \isabound{x}{\isachardot}{\kern0pt}\ {\isasymlbrakk}\isaconst{wfcW}\ \isafree{W}\ \isabound{{\isasymDelta}{\isacharprime}{\kern0pt}}{\isacharsemicolon}{\kern0pt}\ {\isasymAnd}\isabound{{\isasymphi}}{\isachardot}{\kern0pt}\ \isavar{{\isasymDelta}}\ {\isasymturnstile}\ \isabound{{\isasymphi}}\ {\isasymLongrightarrow}\ \isabound{{\isasymDelta}{\isacharprime}{\kern0pt}}\ {\isasymturnstile}\ \isabound{{\isasymphi}}{\isacharsemicolon}{\kern0pt}\ \isabound{{\isasymDelta}{\isacharprime}{\kern0pt}}\ {\isasymturnstile}\ \isafree{sS}\ \isabound{x}{\isacharsemicolon}{\kern0pt}\ \isabound{{\isasymDelta}{\isacharprime}{\kern0pt}}\ {\isasymturnstile}\ \isafree{sMem}\ \isabound{x}\ \isavar{a}{\isasymrbrakk}\ {\isasymLongrightarrow}\ \isabound{{\isasymDelta}{\isacharprime}{\kern0pt}}\ {\isasymturnstile}\ \isafree{sMem}\ {\isacharparenleft}{\kern0pt}\isaconst{bsub}\ \isabound{x}\ \isavar{t}{\isacharparenright}{\kern0pt}\ {\isacharparenleft}{\kern0pt}\isaconst{bsub}\ \isabound{x}\ \isavar{b}{\isacharparenright}{\kern0pt}{\isacharsemicolon}{\kern0pt}\ \isavar{{\isasymDelta}}\ {\isasymturnstile}\ \isafree{sS}\ \isavar{x}{\isacharsemicolon}{\kern0pt}\ \isavar{{\isasymDelta}}\ {\isasymturnstile}\ \isafree{sMem}\ \isavar{x}\ \isavar{a}{\isasymrbrakk}\ {\isasymLongrightarrow}\ \isavar{{\isasymDelta}}\ {\isasymturnstile}\ \isafree{sEq}\ {\isacharparenleft}{\kern0pt}\isafree{gApp}\ {\isacharparenleft}{\kern0pt}\isafree{gLam}\ \isavar{a}\ \isavar{t}{\isacharparenright}{\kern0pt}\ \isavar{x}{\isacharparenright}{\kern0pt}\ {\isacharparenleft}{\kern0pt}\isaconst{bsub}\ \isavar{x}\ \isavar{t}{\isacharparenright}{\kern0pt}}%
}%
\SNIP{Hybrids-Paper-Statements:thm:gml-a-eta-0}{%
\isakeywordONE{thm}\isamarkupfalse%
\ gml{\isacharunderscore}{\kern0pt}a{\isacharunderscore}{\kern0pt}eta%
\isanewline%
}%
\SNIP{Hybrids-Paper-Statements:thm:gml-a-eta-1}{%
\isa{{\isasymlbrakk}\isaconst{wfcW}\ \isafree{W}\ \isavar{{\isasymDelta}}{\isacharsemicolon}{\kern0pt}\ \isavar{{\isasymDelta}}\ {\isasymturnstile}\ \isafree{sS}\ \isavar{a}{\isacharsemicolon}{\kern0pt}\ \isafree{W}\ \isavar{b}{\isacharsemicolon}{\kern0pt}\ {\isasymAnd}\isabound{{\isasymDelta}{\isacharprime}{\kern0pt}}\ \isabound{x}{\isachardot}{\kern0pt}\ {\isasymlbrakk}\isaconst{wfcW}\ \isafree{W}\ \isabound{{\isasymDelta}{\isacharprime}{\kern0pt}}{\isacharsemicolon}{\kern0pt}\ {\isasymAnd}\isabound{{\isasymphi}}{\isachardot}{\kern0pt}\ \isavar{{\isasymDelta}}\ {\isasymturnstile}\ \isabound{{\isasymphi}}\ {\isasymLongrightarrow}\ \isabound{{\isasymDelta}{\isacharprime}{\kern0pt}}\ {\isasymturnstile}\ \isabound{{\isasymphi}}{\isacharsemicolon}{\kern0pt}\ \isabound{{\isasymDelta}{\isacharprime}{\kern0pt}}\ {\isasymturnstile}\ \isafree{sS}\ \isabound{x}{\isacharsemicolon}{\kern0pt}\ \isabound{{\isasymDelta}{\isacharprime}{\kern0pt}}\ {\isasymturnstile}\ \isafree{sMem}\ \isabound{x}\ \isavar{a}{\isasymrbrakk}\ {\isasymLongrightarrow}\ \isabound{{\isasymDelta}{\isacharprime}{\kern0pt}}\ {\isasymturnstile}\ \isafree{sS}\ {\isacharparenleft}{\kern0pt}\isaconst{bsub}\ \isabound{x}\ \isavar{b}{\isacharparenright}{\kern0pt}{\isacharsemicolon}{\kern0pt}\ \isavar{{\isasymDelta}}\ {\isasymturnstile}\ \isafree{sMem}\ \isavar{f}\ {\isacharparenleft}{\kern0pt}\isafree{gPi}\ \isavar{a}\ \isavar{b}{\isacharparenright}{\kern0pt}{\isasymrbrakk}\ {\isasymLongrightarrow}\ \isavar{{\isasymDelta}}\ {\isasymturnstile}\ \isafree{sEq}\ {\isacharparenleft}{\kern0pt}\isafree{gLam}\ \isavar{a}\ {\isacharparenleft}{\kern0pt}\isafree{gApp}\ {\isacharparenleft}{\kern0pt}\isaconst{lift}\ {\isadigit{0}}\ {\isacharparenleft}{\kern0pt}\isaconst{Suc}\ {\isadigit{0}}{\isacharparenright}{\kern0pt}\ \isavar{f}{\isacharparenright}{\kern0pt}\ \isactrlbold v\isactrlsub {\isadigit{0}}{\isacharparenright}{\kern0pt}{\isacharparenright}{\kern0pt}\ \isavar{f}}%
}%
\SNIP{Hybrids-Paper-Statements:thm:gml-a-lam-cong-0}{%
\isakeywordONE{thm}\isamarkupfalse%
\ gml{\isacharunderscore}{\kern0pt}a{\isacharunderscore}{\kern0pt}lam{\isacharunderscore}{\kern0pt}cong%
\isanewline%
}%
\SNIP{Hybrids-Paper-Statements:thm:gml-a-lam-cong-1}{%
\isa{{\isasymlbrakk}\isaconst{wfcW}\ \isafree{W}\ \isavar{{\isasymDelta}}{\isacharsemicolon}{\kern0pt}\ \isavar{{\isasymDelta}}\ {\isasymturnstile}\ \isafree{sS}\ \isavar{a}{\isacharsemicolon}{\kern0pt}\ \isafree{W}\ \isavar{b}{\isacharsemicolon}{\kern0pt}\ \isafree{W}\ \isavar{t}{\isacharsemicolon}{\kern0pt}\ \isafree{W}\ \isavar{t{\isacharprime}{\kern0pt}}{\isacharsemicolon}{\kern0pt}\ {\isasymAnd}\isabound{{\isasymDelta}{\isacharprime}{\kern0pt}}\ \isabound{x}{\isachardot}{\kern0pt}\ {\isasymlbrakk}\isaconst{wfcW}\ \isafree{W}\ \isabound{{\isasymDelta}{\isacharprime}{\kern0pt}}{\isacharsemicolon}{\kern0pt}\ {\isasymAnd}\isabound{{\isasymphi}}{\isachardot}{\kern0pt}\ \isavar{{\isasymDelta}}\ {\isasymturnstile}\ \isabound{{\isasymphi}}\ {\isasymLongrightarrow}\ \isabound{{\isasymDelta}{\isacharprime}{\kern0pt}}\ {\isasymturnstile}\ \isabound{{\isasymphi}}{\isacharsemicolon}{\kern0pt}\ \isabound{{\isasymDelta}{\isacharprime}{\kern0pt}}\ {\isasymturnstile}\ \isafree{sS}\ \isabound{x}{\isacharsemicolon}{\kern0pt}\ \isabound{{\isasymDelta}{\isacharprime}{\kern0pt}}\ {\isasymturnstile}\ \isafree{sMem}\ \isabound{x}\ \isavar{a}{\isasymrbrakk}\ {\isasymLongrightarrow}\ \isabound{{\isasymDelta}{\isacharprime}{\kern0pt}}\ {\isasymturnstile}\ \isafree{sS}\ {\isacharparenleft}{\kern0pt}\isaconst{bsub}\ \isabound{x}\ \isavar{b}{\isacharparenright}{\kern0pt}{\isacharsemicolon}{\kern0pt}\ {\isasymAnd}\isabound{{\isasymDelta}{\isacharprime}{\kern0pt}}\ \isabound{x}{\isachardot}{\kern0pt}\ {\isasymlbrakk}\isaconst{wfcW}\ \isafree{W}\ \isabound{{\isasymDelta}{\isacharprime}{\kern0pt}}{\isacharsemicolon}{\kern0pt}\ {\isasymAnd}\isabound{{\isasymphi}}{\isachardot}{\kern0pt}\ \isavar{{\isasymDelta}}\ {\isasymturnstile}\ \isabound{{\isasymphi}}\ {\isasymLongrightarrow}\ \isabound{{\isasymDelta}{\isacharprime}{\kern0pt}}\ {\isasymturnstile}\ \isabound{{\isasymphi}}{\isacharsemicolon}{\kern0pt}\ \isabound{{\isasymDelta}{\isacharprime}{\kern0pt}}\ {\isasymturnstile}\ \isafree{sS}\ \isabound{x}{\isacharsemicolon}{\kern0pt}\ \isabound{{\isasymDelta}{\isacharprime}{\kern0pt}}\ {\isasymturnstile}\ \isafree{sMem}\ \isabound{x}\ \isavar{a}{\isasymrbrakk}\ {\isasymLongrightarrow}\ \isabound{{\isasymDelta}{\isacharprime}{\kern0pt}}\ {\isasymturnstile}\ \isafree{sMem}\ {\isacharparenleft}{\kern0pt}\isaconst{bsub}\ \isabound{x}\ \isavar{t}{\isacharparenright}{\kern0pt}\ {\isacharparenleft}{\kern0pt}\isaconst{bsub}\ \isabound{x}\ \isavar{b}{\isacharparenright}{\kern0pt}{\isacharsemicolon}{\kern0pt}\ {\isasymAnd}\isabound{{\isasymDelta}{\isacharprime}{\kern0pt}}\ \isabound{x}{\isachardot}{\kern0pt}\ {\isasymlbrakk}\isaconst{wfcW}\ \isafree{W}\ \isabound{{\isasymDelta}{\isacharprime}{\kern0pt}}{\isacharsemicolon}{\kern0pt}\ {\isasymAnd}\isabound{{\isasymphi}}{\isachardot}{\kern0pt}\ \isavar{{\isasymDelta}}\ {\isasymturnstile}\ \isabound{{\isasymphi}}\ {\isasymLongrightarrow}\ \isabound{{\isasymDelta}{\isacharprime}{\kern0pt}}\ {\isasymturnstile}\ \isabound{{\isasymphi}}{\isacharsemicolon}{\kern0pt}\ \isabound{{\isasymDelta}{\isacharprime}{\kern0pt}}\ {\isasymturnstile}\ \isafree{sS}\ \isabound{x}{\isacharsemicolon}{\kern0pt}\ \isabound{{\isasymDelta}{\isacharprime}{\kern0pt}}\ {\isasymturnstile}\ \isafree{sMem}\ \isabound{x}\ \isavar{a}{\isasymrbrakk}\ {\isasymLongrightarrow}\ \isabound{{\isasymDelta}{\isacharprime}{\kern0pt}}\ {\isasymturnstile}\ \isafree{sMem}\ {\isacharparenleft}{\kern0pt}\isaconst{bsub}\ \isabound{x}\ \isavar{t{\isacharprime}{\kern0pt}}{\isacharparenright}{\kern0pt}\ {\isacharparenleft}{\kern0pt}\isaconst{bsub}\ \isabound{x}\ \isavar{b}{\isacharparenright}{\kern0pt}{\isacharsemicolon}{\kern0pt}\ {\isasymAnd}\isabound{{\isasymDelta}{\isacharprime}{\kern0pt}}\ \isabound{x}{\isachardot}{\kern0pt}\ {\isasymlbrakk}\isaconst{wfcW}\ \isafree{W}\ \isabound{{\isasymDelta}{\isacharprime}{\kern0pt}}{\isacharsemicolon}{\kern0pt}\ {\isasymAnd}\isabound{{\isasymphi}}{\isachardot}{\kern0pt}\ \isavar{{\isasymDelta}}\ {\isasymturnstile}\ \isabound{{\isasymphi}}\ {\isasymLongrightarrow}\ \isabound{{\isasymDelta}{\isacharprime}{\kern0pt}}\ {\isasymturnstile}\ \isabound{{\isasymphi}}{\isacharsemicolon}{\kern0pt}\ \isabound{{\isasymDelta}{\isacharprime}{\kern0pt}}\ {\isasymturnstile}\ \isafree{sS}\ \isabound{x}{\isacharsemicolon}{\kern0pt}\ \isabound{{\isasymDelta}{\isacharprime}{\kern0pt}}\ {\isasymturnstile}\ \isafree{sMem}\ \isabound{x}\ \isavar{a}{\isasymrbrakk}\ {\isasymLongrightarrow}\ \isabound{{\isasymDelta}{\isacharprime}{\kern0pt}}\ {\isasymturnstile}\ \isafree{sEq}\ {\isacharparenleft}{\kern0pt}\isaconst{bsub}\ \isabound{x}\ \isavar{t}{\isacharparenright}{\kern0pt}\ {\isacharparenleft}{\kern0pt}\isaconst{bsub}\ \isabound{x}\ \isavar{t{\isacharprime}{\kern0pt}}{\isacharparenright}{\kern0pt}{\isasymrbrakk}\ {\isasymLongrightarrow}\ \isavar{{\isasymDelta}}\ {\isasymturnstile}\ \isafree{sEq}\ {\isacharparenleft}{\kern0pt}\isafree{gLam}\ \isavar{a}\ \isavar{t}{\isacharparenright}{\kern0pt}\ {\isacharparenleft}{\kern0pt}\isafree{gLam}\ \isavar{a}\ \isavar{t{\isacharprime}{\kern0pt}}{\isacharparenright}{\kern0pt}}%
}%
\SNIP{Hybrids-Paper-Statements:thm:gml-a-lam-mem-0}{%
\isakeywordONE{thm}\isamarkupfalse%
\ gml{\isacharunderscore}{\kern0pt}a{\isacharunderscore}{\kern0pt}lam{\isacharunderscore}{\kern0pt}mem%
\isanewline%
}%
\SNIP{Hybrids-Paper-Statements:thm:gml-a-lam-mem-1}{%
\isa{{\isasymlbrakk}\isaconst{wfcW}\ \isafree{W}\ \isavar{{\isasymDelta}}{\isacharsemicolon}{\kern0pt}\ \isavar{{\isasymDelta}}\ {\isasymturnstile}\ \isafree{sS}\ \isavar{a}{\isacharsemicolon}{\kern0pt}\ \isafree{W}\ \isavar{b}{\isacharsemicolon}{\kern0pt}\ \isafree{W}\ \isavar{t}{\isacharsemicolon}{\kern0pt}\ {\isasymAnd}\isabound{{\isasymDelta}{\isacharprime}{\kern0pt}}\ \isabound{x}{\isachardot}{\kern0pt}\ {\isasymlbrakk}\isaconst{wfcW}\ \isafree{W}\ \isabound{{\isasymDelta}{\isacharprime}{\kern0pt}}{\isacharsemicolon}{\kern0pt}\ {\isasymAnd}\isabound{{\isasymphi}}{\isachardot}{\kern0pt}\ \isavar{{\isasymDelta}}\ {\isasymturnstile}\ \isabound{{\isasymphi}}\ {\isasymLongrightarrow}\ \isabound{{\isasymDelta}{\isacharprime}{\kern0pt}}\ {\isasymturnstile}\ \isabound{{\isasymphi}}{\isacharsemicolon}{\kern0pt}\ \isabound{{\isasymDelta}{\isacharprime}{\kern0pt}}\ {\isasymturnstile}\ \isafree{sS}\ \isabound{x}{\isacharsemicolon}{\kern0pt}\ \isabound{{\isasymDelta}{\isacharprime}{\kern0pt}}\ {\isasymturnstile}\ \isafree{sMem}\ \isabound{x}\ \isavar{a}{\isasymrbrakk}\ {\isasymLongrightarrow}\ \isabound{{\isasymDelta}{\isacharprime}{\kern0pt}}\ {\isasymturnstile}\ \isafree{sS}\ {\isacharparenleft}{\kern0pt}\isaconst{bsub}\ \isabound{x}\ \isavar{b}{\isacharparenright}{\kern0pt}{\isacharsemicolon}{\kern0pt}\ {\isasymAnd}\isabound{{\isasymDelta}{\isacharprime}{\kern0pt}}\ \isabound{x}{\isachardot}{\kern0pt}\ {\isasymlbrakk}\isaconst{wfcW}\ \isafree{W}\ \isabound{{\isasymDelta}{\isacharprime}{\kern0pt}}{\isacharsemicolon}{\kern0pt}\ {\isasymAnd}\isabound{{\isasymphi}}{\isachardot}{\kern0pt}\ \isavar{{\isasymDelta}}\ {\isasymturnstile}\ \isabound{{\isasymphi}}\ {\isasymLongrightarrow}\ \isabound{{\isasymDelta}{\isacharprime}{\kern0pt}}\ {\isasymturnstile}\ \isabound{{\isasymphi}}{\isacharsemicolon}{\kern0pt}\ \isabound{{\isasymDelta}{\isacharprime}{\kern0pt}}\ {\isasymturnstile}\ \isafree{sS}\ \isabound{x}{\isacharsemicolon}{\kern0pt}\ \isabound{{\isasymDelta}{\isacharprime}{\kern0pt}}\ {\isasymturnstile}\ \isafree{sMem}\ \isabound{x}\ \isavar{a}{\isasymrbrakk}\ {\isasymLongrightarrow}\ \isabound{{\isasymDelta}{\isacharprime}{\kern0pt}}\ {\isasymturnstile}\ \isafree{sMem}\ {\isacharparenleft}{\kern0pt}\isaconst{bsub}\ \isabound{x}\ \isavar{t}{\isacharparenright}{\kern0pt}\ {\isacharparenleft}{\kern0pt}\isaconst{bsub}\ \isabound{x}\ \isavar{b}{\isacharparenright}{\kern0pt}{\isasymrbrakk}\ {\isasymLongrightarrow}\ \isavar{{\isasymDelta}}\ {\isasymturnstile}\ \isafree{sMem}\ {\isacharparenleft}{\kern0pt}\isafree{gLam}\ \isavar{a}\ \isavar{t}{\isacharparenright}{\kern0pt}\ {\isacharparenleft}{\kern0pt}\isafree{gPi}\ \isavar{a}\ \isavar{b}{\isacharparenright}{\kern0pt}}%
}%
\SNIP{Hybrids-Paper-Statements:thm:gml-a-pi-S-0}{%
\isakeywordONE{thm}\isamarkupfalse%
\ gml{\isacharunderscore}{\kern0pt}a{\isacharunderscore}{\kern0pt}pi{\isacharunderscore}{\kern0pt}S%
\isanewline%
}%
\SNIP{Hybrids-Paper-Statements:thm:gml-a-pi-S-1}{%
\isa{{\isasymlbrakk}\isaconst{wfcW}\ \isafree{W}\ \isavar{{\isasymDelta}}{\isacharsemicolon}{\kern0pt}\ \isavar{{\isasymDelta}}\ {\isasymturnstile}\ \isafree{sS}\ \isavar{a}{\isacharsemicolon}{\kern0pt}\ \isafree{W}\ \isavar{b}{\isacharsemicolon}{\kern0pt}\ {\isasymAnd}\isabound{{\isasymDelta}{\isacharprime}{\kern0pt}}\ \isabound{x}{\isachardot}{\kern0pt}\ {\isasymlbrakk}\isaconst{wfcW}\ \isafree{W}\ \isabound{{\isasymDelta}{\isacharprime}{\kern0pt}}{\isacharsemicolon}{\kern0pt}\ {\isasymAnd}\isabound{{\isasymphi}}{\isachardot}{\kern0pt}\ \isavar{{\isasymDelta}}\ {\isasymturnstile}\ \isabound{{\isasymphi}}\ {\isasymLongrightarrow}\ \isabound{{\isasymDelta}{\isacharprime}{\kern0pt}}\ {\isasymturnstile}\ \isabound{{\isasymphi}}{\isacharsemicolon}{\kern0pt}\ \isabound{{\isasymDelta}{\isacharprime}{\kern0pt}}\ {\isasymturnstile}\ \isafree{sS}\ \isabound{x}{\isacharsemicolon}{\kern0pt}\ \isabound{{\isasymDelta}{\isacharprime}{\kern0pt}}\ {\isasymturnstile}\ \isafree{sMem}\ \isabound{x}\ \isavar{a}{\isasymrbrakk}\ {\isasymLongrightarrow}\ \isabound{{\isasymDelta}{\isacharprime}{\kern0pt}}\ {\isasymturnstile}\ \isafree{sS}\ {\isacharparenleft}{\kern0pt}\isaconst{bsub}\ \isabound{x}\ \isavar{b}{\isacharparenright}{\kern0pt}{\isasymrbrakk}\ {\isasymLongrightarrow}\ \isavar{{\isasymDelta}}\ {\isasymturnstile}\ \isafree{sS}\ {\isacharparenleft}{\kern0pt}\isafree{gPi}\ \isavar{a}\ \isavar{b}{\isacharparenright}{\kern0pt}}%
}%
\SNIP{Hybrids-Paper-Statements:thm:gml-a-pi-cong-0}{%
\isakeywordONE{thm}\isamarkupfalse%
\ gml{\isacharunderscore}{\kern0pt}a{\isacharunderscore}{\kern0pt}pi{\isacharunderscore}{\kern0pt}cong%
\isanewline%
}%
\SNIP{Hybrids-Paper-Statements:thm:gml-a-pi-cong-1}{%
\isa{{\isasymlbrakk}\isaconst{wfcW}\ \isafree{W}\ \isavar{{\isasymDelta}}{\isacharsemicolon}{\kern0pt}\ \isavar{{\isasymDelta}}\ {\isasymturnstile}\ \isafree{sEq}\ \isavar{a}\ \isavar{a{\isacharprime}{\kern0pt}}{\isacharsemicolon}{\kern0pt}\ \isafree{W}\ \isavar{b}{\isacharsemicolon}{\kern0pt}\ \isafree{W}\ \isavar{b{\isacharprime}{\kern0pt}}{\isacharsemicolon}{\kern0pt}\ {\isasymAnd}\isabound{{\isasymDelta}{\isacharprime}{\kern0pt}}\ \isabound{x}{\isachardot}{\kern0pt}\ {\isasymlbrakk}\isaconst{wfcW}\ \isafree{W}\ \isabound{{\isasymDelta}{\isacharprime}{\kern0pt}}{\isacharsemicolon}{\kern0pt}\ {\isasymAnd}\isabound{{\isasymphi}}{\isachardot}{\kern0pt}\ \isavar{{\isasymDelta}}\ {\isasymturnstile}\ \isabound{{\isasymphi}}\ {\isasymLongrightarrow}\ \isabound{{\isasymDelta}{\isacharprime}{\kern0pt}}\ {\isasymturnstile}\ \isabound{{\isasymphi}}{\isacharsemicolon}{\kern0pt}\ \isabound{{\isasymDelta}{\isacharprime}{\kern0pt}}\ {\isasymturnstile}\ \isafree{sS}\ \isabound{x}{\isacharsemicolon}{\kern0pt}\ \isabound{{\isasymDelta}{\isacharprime}{\kern0pt}}\ {\isasymturnstile}\ \isafree{sMem}\ \isabound{x}\ \isavar{a}{\isasymrbrakk}\ {\isasymLongrightarrow}\ \isabound{{\isasymDelta}{\isacharprime}{\kern0pt}}\ {\isasymturnstile}\ \isafree{sS}\ {\isacharparenleft}{\kern0pt}\isaconst{bsub}\ \isabound{x}\ \isavar{b}{\isacharparenright}{\kern0pt}{\isacharsemicolon}{\kern0pt}\ {\isasymAnd}\isabound{{\isasymDelta}{\isacharprime}{\kern0pt}}\ \isabound{x}{\isachardot}{\kern0pt}\ {\isasymlbrakk}\isaconst{wfcW}\ \isafree{W}\ \isabound{{\isasymDelta}{\isacharprime}{\kern0pt}}{\isacharsemicolon}{\kern0pt}\ {\isasymAnd}\isabound{{\isasymphi}}{\isachardot}{\kern0pt}\ \isavar{{\isasymDelta}}\ {\isasymturnstile}\ \isabound{{\isasymphi}}\ {\isasymLongrightarrow}\ \isabound{{\isasymDelta}{\isacharprime}{\kern0pt}}\ {\isasymturnstile}\ \isabound{{\isasymphi}}{\isacharsemicolon}{\kern0pt}\ \isabound{{\isasymDelta}{\isacharprime}{\kern0pt}}\ {\isasymturnstile}\ \isafree{sS}\ \isabound{x}{\isacharsemicolon}{\kern0pt}\ \isabound{{\isasymDelta}{\isacharprime}{\kern0pt}}\ {\isasymturnstile}\ \isafree{sMem}\ \isabound{x}\ \isavar{a{\isacharprime}{\kern0pt}}{\isasymrbrakk}\ {\isasymLongrightarrow}\ \isabound{{\isasymDelta}{\isacharprime}{\kern0pt}}\ {\isasymturnstile}\ \isafree{sS}\ {\isacharparenleft}{\kern0pt}\isaconst{bsub}\ \isabound{x}\ \isavar{b{\isacharprime}{\kern0pt}}{\isacharparenright}{\kern0pt}{\isacharsemicolon}{\kern0pt}\ {\isasymAnd}\isabound{{\isasymDelta}{\isacharprime}{\kern0pt}}\ \isabound{x}{\isachardot}{\kern0pt}\ {\isasymlbrakk}\isaconst{wfcW}\ \isafree{W}\ \isabound{{\isasymDelta}{\isacharprime}{\kern0pt}}{\isacharsemicolon}{\kern0pt}\ {\isasymAnd}\isabound{{\isasymphi}}{\isachardot}{\kern0pt}\ \isavar{{\isasymDelta}}\ {\isasymturnstile}\ \isabound{{\isasymphi}}\ {\isasymLongrightarrow}\ \isabound{{\isasymDelta}{\isacharprime}{\kern0pt}}\ {\isasymturnstile}\ \isabound{{\isasymphi}}{\isacharsemicolon}{\kern0pt}\ \isabound{{\isasymDelta}{\isacharprime}{\kern0pt}}\ {\isasymturnstile}\ \isafree{sS}\ \isabound{x}{\isacharsemicolon}{\kern0pt}\ \isabound{{\isasymDelta}{\isacharprime}{\kern0pt}}\ {\isasymturnstile}\ \isafree{sMem}\ \isabound{x}\ \isavar{a}{\isasymrbrakk}\ {\isasymLongrightarrow}\ \isabound{{\isasymDelta}{\isacharprime}{\kern0pt}}\ {\isasymturnstile}\ \isafree{sEq}\ {\isacharparenleft}{\kern0pt}\isaconst{bsub}\ \isabound{x}\ \isavar{b}{\isacharparenright}{\kern0pt}\ {\isacharparenleft}{\kern0pt}\isaconst{bsub}\ \isabound{x}\ \isavar{b{\isacharprime}{\kern0pt}}{\isacharparenright}{\kern0pt}{\isasymrbrakk}\ {\isasymLongrightarrow}\ \isavar{{\isasymDelta}}\ {\isasymturnstile}\ \isafree{sEq}\ {\isacharparenleft}{\kern0pt}\isafree{gPi}\ \isavar{a}\ \isavar{b}{\isacharparenright}{\kern0pt}\ {\isacharparenleft}{\kern0pt}\isafree{gPi}\ \isavar{a{\isacharprime}{\kern0pt}}\ \isavar{b{\isacharprime}{\kern0pt}}{\isacharparenright}{\kern0pt}}%
}%
\SNIP{Hybrids-Paper-Statements:context:gml-fu-0}{%
\isakeywordONE{context}\isamarkupfalse%
\ gml{\isacharunderscore}{\kern0pt}fu%
}%
\SNIP{Hybrids-Paper-Statements:thm:gml-a-u-fin-0}{%
\isakeywordONE{thm}\isamarkupfalse%
\ gml{\isacharunderscore}{\kern0pt}a{\isacharunderscore}{\kern0pt}u{\isacharunderscore}{\kern0pt}fin%
\isanewline%
}%
\SNIP{Hybrids-Paper-Statements:thm:gml-a-u-fin-1}{%
\isa{{\isasymlbrakk}\isaconst{wfcW}\ \isafree{W}\ \isavar{{\isasymDelta}}{\isacharsemicolon}{\kern0pt}\ {\isasymAnd}\isabound{{\isasymphi}}{\isachardot}{\kern0pt}\ \isafree{gBase}\ {\isasymturnstile}\ \isabound{{\isasymphi}}\ {\isasymLongrightarrow}\ \isavar{{\isasymDelta}}\ {\isasymturnstile}\ \isabound{{\isasymphi}}{\isasymrbrakk}\ {\isasymLongrightarrow}\ \isavar{{\isasymDelta}}\ {\isasymturnstile}\ \isafree{sMem}\ {\isacharparenleft}{\kern0pt}\isafree{gFin}\ \isavar{k}{\isacharparenright}{\kern0pt}\ \isafree{gU}}%
}%
\SNIP{Hybrids-Paper-Statements:thm:gml-a-u-pi-0}{%
\isakeywordONE{thm}\isamarkupfalse%
\ gml{\isacharunderscore}{\kern0pt}a{\isacharunderscore}{\kern0pt}u{\isacharunderscore}{\kern0pt}pi%
\isanewline%
}%
\SNIP{Hybrids-Paper-Statements:thm:gml-a-u-pi-1}{%
\isa{{\isasymlbrakk}\isaconst{wfcW}\ \isafree{W}\ \isavar{{\isasymDelta}}{\isacharsemicolon}{\kern0pt}\ {\isasymAnd}\isabound{{\isasymphi}}{\isachardot}{\kern0pt}\ \isafree{gBase}\ {\isasymturnstile}\ \isabound{{\isasymphi}}\ {\isasymLongrightarrow}\ \isavar{{\isasymDelta}}\ {\isasymturnstile}\ \isabound{{\isasymphi}}{\isacharsemicolon}{\kern0pt}\ \isavar{{\isasymDelta}}\ {\isasymturnstile}\ \isafree{sMem}\ \isavar{a}\ \isafree{gU}{\isacharsemicolon}{\kern0pt}\ \isafree{W}\ \isavar{b}{\isacharsemicolon}{\kern0pt}\ {\isasymAnd}\isabound{{\isasymDelta}{\isacharprime}{\kern0pt}}\ \isabound{x}{\isachardot}{\kern0pt}\ {\isasymlbrakk}\isaconst{wfcW}\ \isafree{W}\ \isabound{{\isasymDelta}{\isacharprime}{\kern0pt}}{\isacharsemicolon}{\kern0pt}\ {\isasymAnd}\isabound{{\isasymphi}}{\isachardot}{\kern0pt}\ \isavar{{\isasymDelta}}\ {\isasymturnstile}\ \isabound{{\isasymphi}}\ {\isasymLongrightarrow}\ \isabound{{\isasymDelta}{\isacharprime}{\kern0pt}}\ {\isasymturnstile}\ \isabound{{\isasymphi}}{\isacharsemicolon}{\kern0pt}\ \isabound{{\isasymDelta}{\isacharprime}{\kern0pt}}\ {\isasymturnstile}\ \isafree{sS}\ \isabound{x}{\isacharsemicolon}{\kern0pt}\ \isabound{{\isasymDelta}{\isacharprime}{\kern0pt}}\ {\isasymturnstile}\ \isafree{sMem}\ \isabound{x}\ \isavar{a}{\isasymrbrakk}\ {\isasymLongrightarrow}\ \isabound{{\isasymDelta}{\isacharprime}{\kern0pt}}\ {\isasymturnstile}\ \isafree{sMem}\ {\isacharparenleft}{\kern0pt}\isaconst{bsub}\ \isabound{x}\ \isavar{b}{\isacharparenright}{\kern0pt}\ \isafree{gU}{\isasymrbrakk}\ {\isasymLongrightarrow}\ \isavar{{\isasymDelta}}\ {\isasymturnstile}\ \isafree{sMem}\ {\isacharparenleft}{\kern0pt}\isafree{gPi}\ \isavar{a}\ \isavar{b}{\isacharparenright}{\kern0pt}\ \isafree{gU}}%
}%
\SNIP{Hybrids-Paper-Statements:context:gml-jsig-0}{%
\isakeywordONE{context}\isamarkupfalse%
\ gml{\isacharunderscore}{\kern0pt}jsig%
}%
\SNIP{Hybrids-Paper-Statements:thm:gml-c-WT-0}{%
\isakeywordONE{thm}\isamarkupfalse%
\ gml{\isacharunderscore}{\kern0pt}c{\isacharunderscore}{\kern0pt}WT%
\isanewline%
}%
\SNIP{Hybrids-Paper-Statements:thm:gml-c-WT-1}{%
\isa{{\isasymlbrakk}{\isasymforall}\isabound{i}{\isachardot}{\kern0pt}\ \isafree{W}\ {\isacharparenleft}{\kern0pt}\isavar{{\isasymtau}}\ \isabound{i}{\isacharparenright}{\kern0pt}{\isacharsemicolon}{\kern0pt}\ \isafree{W}\ \isavar{u}{\isasymrbrakk}\ {\isasymLongrightarrow}\ \isafree{W}\ {\isacharparenleft}{\kern0pt}\isafree{cT}\ \isavar{{\isasymtau}}\ \isavar{u}\ \isavar{A}{\isacharparenright}{\kern0pt}}%
}%
\SNIP{Hybrids-Paper-Statements:thm:gml-c-ext-bsub-0}{%
\isakeywordONE{thm}\isamarkupfalse%
\ gml{\isacharunderscore}{\kern0pt}c{\isacharunderscore}{\kern0pt}ext{\isacharunderscore}{\kern0pt}bsub%
\isanewline%
}%
\SNIP{Hybrids-Paper-Statements:thm:gml-c-ext-bsub-1}{%
\isa{\isafree{cT}\ {\isacharparenleft}{\kern0pt}\isaconst{case{\isacharunderscore}{\kern0pt}nat}\ \isavar{x}\ \isavar{{\isasymtau}}{\isacharparenright}{\kern0pt}\ \isavar{u}\ \isavar{B}\ {\isacharequal}{\kern0pt}\ \isaconst{bsub}\ \isavar{x}\ {\isacharparenleft}{\kern0pt}\isafree{cT}\ {\isacharparenleft}{\kern0pt}\isaconst{subf{\isacharunderscore}{\kern0pt}lift}\ {\isadigit{0}}\ {\isacharparenleft}{\kern0pt}\isaconst{Suc}\ {\isadigit{0}}{\isacharparenright}{\kern0pt}\ \isavar{{\isasymtau}}{\isacharparenright}{\kern0pt}\ {\isacharparenleft}{\kern0pt}\isaconst{lift}\ {\isadigit{0}}\ {\isacharparenleft}{\kern0pt}\isaconst{Suc}\ {\isadigit{0}}{\isacharparenright}{\kern0pt}\ \isavar{u}{\isacharparenright}{\kern0pt}\ \isavar{B}{\isacharparenright}{\kern0pt}\isasep\isanewline%
}%
\SNIP{Hybrids-Paper-Statements:thm:gml-c-ext-bsub-2}{%
\isafree{cO}\ {\isacharparenleft}{\kern0pt}\isaconst{case{\isacharunderscore}{\kern0pt}nat}\ \isavar{x}\ \isavar{{\isasymtau}}{\isacharparenright}{\kern0pt}\ \isavar{u}\ \isavar{b}\ {\isacharequal}{\kern0pt}\ \isaconst{bsub}\ \isavar{x}\ {\isacharparenleft}{\kern0pt}\isafree{cO}\ {\isacharparenleft}{\kern0pt}\isaconst{subf{\isacharunderscore}{\kern0pt}lift}\ {\isadigit{0}}\ {\isacharparenleft}{\kern0pt}\isaconst{Suc}\ {\isadigit{0}}{\isacharparenright}{\kern0pt}\ \isavar{{\isasymtau}}{\isacharparenright}{\kern0pt}\ {\isacharparenleft}{\kern0pt}\isaconst{lift}\ {\isadigit{0}}\ {\isacharparenleft}{\kern0pt}\isaconst{Suc}\ {\isadigit{0}}{\isacharparenright}{\kern0pt}\ \isavar{u}{\isacharparenright}{\kern0pt}\ \isavar{b}{\isacharparenright}{\kern0pt}}%
}%
\SNIP{Hybrids-Paper-Statements:thm:gml-c-liftT-0}{%
\isakeywordONE{thm}\isamarkupfalse%
\ gml{\isacharunderscore}{\kern0pt}c{\isacharunderscore}{\kern0pt}liftT%
\isanewline%
}%
\SNIP{Hybrids-Paper-Statements:thm:gml-c-liftT-1}{%
\isa{\isafree{cT}\ \isavar{{\isasymtau}}\ \isavar{u}\ {\isacharparenleft}{\kern0pt}\isafree{jlT}\ \isavar{A}{\isacharparenright}{\kern0pt}\ {\isacharequal}{\kern0pt}\ \isafree{cT}\ {\isacharparenleft}{\kern0pt}{\isasymlambda}\isabound{i}{\isachardot}{\kern0pt}\ \isavar{{\isasymtau}}\ {\isacharparenleft}{\kern0pt}\isaconst{Suc}\ \isabound{i}{\isacharparenright}{\kern0pt}{\isacharparenright}{\kern0pt}\ \isavar{u}\ \isavar{A}}%
}%
\SNIP{Hybrids-Paper-Statements:thm:gml-c-subT-0}{%
\isakeywordONE{thm}\isamarkupfalse%
\ gml{\isacharunderscore}{\kern0pt}c{\isacharunderscore}{\kern0pt}subT%
\isanewline%
}%
\SNIP{Hybrids-Paper-Statements:thm:gml-c-subT-1}{%
\isa{\isafree{cT}\ \isavar{{\isasymtau}}\ \isavar{u}\ {\isacharparenleft}{\kern0pt}\isafree{jsT}\ \isavar{{\isasymsigma}}\ \isavar{A}{\isacharparenright}{\kern0pt}\ {\isacharequal}{\kern0pt}\ \isafree{cT}\ {\isacharparenleft}{\kern0pt}{\isasymlambda}\isabound{i}{\isachardot}{\kern0pt}\ \isafree{cO}\ \isavar{{\isasymtau}}\ \isavar{u}\ {\isacharparenleft}{\kern0pt}\isavar{{\isasymsigma}}\ \isabound{i}{\isacharparenright}{\kern0pt}{\isacharparenright}{\kern0pt}\ \isavar{u}\ \isavar{A}}%
}%
\SNIP{Hybrids-Paper-Statements:thm:gml-c-subfT-0}{%
\isakeywordONE{thm}\isamarkupfalse%
\ gml{\isacharunderscore}{\kern0pt}c{\isacharunderscore}{\kern0pt}subfT%
\isanewline%
}%
\SNIP{Hybrids-Paper-Statements:thm:gml-c-subfT-1}{%
\isa{\isavar{{\isasymrho}}\ {\isasymdownharpoonleft}\ \isafree{cT}\ \isavar{{\isasymtau}}\ \isavar{u}\ \isavar{A}\ {\isacharequal}{\kern0pt}\ \isafree{cT}\ {\isacharparenleft}{\kern0pt}{\isasymlambda}\isabound{i}{\isachardot}{\kern0pt}\ \isavar{{\isasymrho}}\ {\isasymdownharpoonleft}\ \isavar{{\isasymtau}}\ \isabound{i}{\isacharparenright}{\kern0pt}\ {\isacharparenleft}{\kern0pt}\isavar{{\isasymrho}}\ {\isasymdownharpoonleft}\ \isavar{u}{\isacharparenright}{\kern0pt}\ \isavar{A}}%
}%
\SNIP{Hybrids-Paper-Statements:thm:gml-c-var-0}{%
\isakeywordONE{thm}\isamarkupfalse%
\ gml{\isacharunderscore}{\kern0pt}c{\isacharunderscore}{\kern0pt}var%
\isanewline%
}%
\SNIP{Hybrids-Paper-Statements:thm:gml-c-var-1}{%
\isa{\isafree{cO}\ \isavar{{\isasymtau}}\ \isavar{u}\ {\isacharparenleft}{\kern0pt}\isafree{jV}\ \isavar{i}{\isacharparenright}{\kern0pt}\ {\isacharequal}{\kern0pt}\ \isavar{{\isasymtau}}\ \isavar{i}}%
}%
\SNIP{Hybrids-Paper-Statements:thm:gml-eqMor-ok-0}{%
\isakeywordONE{thm}\isamarkupfalse%
\ gml{\isacharunderscore}{\kern0pt}eqMor{\isacharunderscore}{\kern0pt}ok%
\isanewline%
}%
\SNIP{Hybrids-Paper-Statements:thm:gml-eqMor-ok-1}{%
\isa{{\isasymlbrakk}\isavar{k}\ {\isasymle}\ \isaconst{length}\ \isavar{{\isasymGamma}}{\isacharsemicolon}{\kern0pt}\ \isaconst{gml{\isacharunderscore}{\kern0pt}Mor}\ \isavar{{\isasymDelta}}\ {\isacharparenleft}{\kern0pt}{\isasymlambda}\isabound{i}{\isachardot}{\kern0pt}\ \isavar{{\isasymsigma}}\ {\isacharparenleft}{\kern0pt}\isavar{k}\ {\isacharplus}{\kern0pt}\ \isabound{i}{\isacharparenright}{\kern0pt}{\isacharparenright}{\kern0pt}\ {\isacharparenleft}{\kern0pt}\isaconst{drop}\ \isavar{k}\ \isavar{{\isasymGamma}}{\isacharparenright}{\kern0pt}{\isacharsemicolon}{\kern0pt}\ {\isasymAnd}\isabound{i}{\isachardot}{\kern0pt}\ \isabound{i}\ {\isacharless}{\kern0pt}\ \isavar{k}\ {\isasymLongrightarrow}\ \isaconst{gml{\isacharunderscore}{\kern0pt}ElEq}\ \isavar{{\isasymDelta}}\ {\isacharparenleft}{\kern0pt}\isavar{{\isasymsigma}}\ \isabound{i}{\isacharparenright}{\kern0pt}\ {\isacharparenleft}{\kern0pt}\isavar{{\isasymsigma}{\isacharprime}{\kern0pt}}\ \isabound{i}{\isacharparenright}{\kern0pt}\ {\isacharparenleft}{\kern0pt}\isafree{jsT}\ {\isacharparenleft}{\kern0pt}{\isasymlambda}\isabound{j}{\isachardot}{\kern0pt}\ \isavar{{\isasymsigma}}\ {\isacharparenleft}{\kern0pt}\isaconst{Suc}\ {\isacharparenleft}{\kern0pt}\isabound{i}\ {\isacharplus}{\kern0pt}\ \isabound{j}{\isacharparenright}{\kern0pt}{\isacharparenright}{\kern0pt}{\isacharparenright}{\kern0pt}\ {\isacharparenleft}{\kern0pt}\isavar{{\isasymGamma}}\ {\isacharbang}{\kern0pt}\ \isabound{i}{\isacharparenright}{\kern0pt}{\isacharparenright}{\kern0pt}{\isacharsemicolon}{\kern0pt}\ \isaconst{gml{\isacharunderscore}{\kern0pt}ok}\ \isavar{{\isasymTheta}}\ \isavar{{\isasymtau}}\ \isavar{{\isasymDelta}}{\isasymrbrakk}\ {\isasymLongrightarrow}\ \isaconst{gml{\isacharunderscore}{\kern0pt}ok}\ \isavar{{\isasymTheta}}\ {\isacharparenleft}{\kern0pt}{\isasymlambda}\isabound{i}{\isachardot}{\kern0pt}\ \isafree{cO}\ \isavar{{\isasymtau}}\ \isafree{gU}\ {\isacharparenleft}{\kern0pt}\isavar{{\isasymsigma}}\ \isabound{i}{\isacharparenright}{\kern0pt}{\isacharparenright}{\kern0pt}\ \isavar{{\isasymGamma}}}%
}%
\SNIP{Hybrids-Paper-Statements:thm:gml-leib-chain-0}{%
\isakeywordONE{thm}\isamarkupfalse%
\ gml{\isacharunderscore}{\kern0pt}leib{\isacharunderscore}{\kern0pt}chain%
\isanewline%
}%
\SNIP{Hybrids-Paper-Statements:thm:gml-leib-chain-1}{%
\isa{{\isasymlbrakk}{\isasymAnd}\isabound{f}\ \isabound{m}\ \isabound{x}\ \isabound{x{\isacharprime}{\kern0pt}}\ \isabound{X}{\isachardot}{\kern0pt}\ {\isasymlbrakk}\isavar{{\isasymTheta}}\ {\isasymturnstile}\ \isafree{sEq}\ \isabound{x}\ \isabound{x{\isacharprime}{\kern0pt}}{\isacharsemicolon}{\kern0pt}\ \isavar{{\isasymTheta}}\ {\isasymturnstile}\ \isafree{sEq}\ \isabound{X}\ {\isacharparenleft}{\kern0pt}\isavar{G}\ {\isacharparenleft}{\kern0pt}\isabound{f}{\isacharparenleft}{\kern0pt}\isabound{m}\ {\isacharcolon}{\kern0pt}{\isacharequal}{\kern0pt}\ \isabound{x}{\isacharparenright}{\kern0pt}{\isacharparenright}{\kern0pt}{\isacharparenright}{\kern0pt}{\isacharsemicolon}{\kern0pt}\ \isafree{W}\ \isabound{X}{\isacharsemicolon}{\kern0pt}\ {\isasymforall}\isabound{i}{\isachardot}{\kern0pt}\ \isafree{W}\ {\isacharparenleft}{\kern0pt}\isabound{f}\ \isabound{i}{\isacharparenright}{\kern0pt}{\isasymrbrakk}\ {\isasymLongrightarrow}\ \isavar{{\isasymTheta}}\ {\isasymturnstile}\ \isafree{sEq}\ \isabound{X}\ {\isacharparenleft}{\kern0pt}\isavar{G}\ {\isacharparenleft}{\kern0pt}\isabound{f}{\isacharparenleft}{\kern0pt}\isabound{m}\ {\isacharcolon}{\kern0pt}{\isacharequal}{\kern0pt}\ \isabound{x{\isacharprime}{\kern0pt}}{\isacharparenright}{\kern0pt}{\isacharparenright}{\kern0pt}{\isacharparenright}{\kern0pt}{\isacharsemicolon}{\kern0pt}\ \isavar{{\isasymTheta}}\ {\isasymturnstile}\ \isafree{sS}\ {\isacharparenleft}{\kern0pt}\isavar{G}\ \isavar{{\isasymrho}}{\isacharparenright}{\kern0pt}{\isacharsemicolon}{\kern0pt}\ {\isasymforall}\isabound{i}{\isachardot}{\kern0pt}\ \isafree{W}\ {\isacharparenleft}{\kern0pt}\isavar{{\isasymrho}}\ \isabound{i}{\isacharparenright}{\kern0pt}{\isacharsemicolon}{\kern0pt}\ {\isasymforall}\isabound{i}{\isachardot}{\kern0pt}\ \isafree{W}\ {\isacharparenleft}{\kern0pt}\isavar{{\isasymrho}{\isacharprime}{\kern0pt}}\ \isabound{i}{\isacharparenright}{\kern0pt}{\isacharsemicolon}{\kern0pt}\ {\isasymAnd}\isabound{i}{\isachardot}{\kern0pt}\ \isabound{i}\ {\isacharless}{\kern0pt}\ \isavar{k}\ {\isasymLongrightarrow}\ \isavar{{\isasymTheta}}\ {\isasymturnstile}\ \isafree{sEq}\ {\isacharparenleft}{\kern0pt}\isavar{{\isasymrho}}\ \isabound{i}{\isacharparenright}{\kern0pt}\ {\isacharparenleft}{\kern0pt}\isavar{{\isasymrho}{\isacharprime}{\kern0pt}}\ \isabound{i}{\isacharparenright}{\kern0pt}{\isacharsemicolon}{\kern0pt}\ {\isasymAnd}\isabound{i}{\isachardot}{\kern0pt}\ \isavar{k}\ {\isasymle}\ \isabound{i}\ {\isasymLongrightarrow}\ \isavar{{\isasymrho}{\isacharprime}{\kern0pt}}\ \isabound{i}\ {\isacharequal}{\kern0pt}\ \isavar{{\isasymrho}}\ \isabound{i}{\isasymrbrakk}\ {\isasymLongrightarrow}\ \isavar{{\isasymTheta}}\ {\isasymturnstile}\ \isafree{sEq}\ {\isacharparenleft}{\kern0pt}\isavar{G}\ \isavar{{\isasymrho}}{\isacharparenright}{\kern0pt}\ {\isacharparenleft}{\kern0pt}\isavar{G}\ \isavar{{\isasymrho}{\isacharprime}{\kern0pt}}{\isacharparenright}{\kern0pt}}%
}%
\SNIP{Hybrids-Paper-Statements:thm:gml-s-general-0}{%
\isakeywordONE{thm}\isamarkupfalse%
\ gml{\isacharunderscore}{\kern0pt}s{\isacharunderscore}{\kern0pt}general%
\isanewline%
}%
\SNIP{Hybrids-Paper-Statements:thm:gml-s-general-1}{%
\isa{\isaconst{gml{\isacharunderscore}{\kern0pt}Ty}\ \isavar{{\isasymGamma}}\ \isavar{A}\ {\isasymLongrightarrow}\ \isaconst{gml{\isacharunderscore}{\kern0pt}El}\ {\isacharparenleft}{\kern0pt}\isavar{A}\ {\isacharhash}{\kern0pt}\ \isavar{{\isasymGamma}}{\isacharparenright}{\kern0pt}\ {\isacharparenleft}{\kern0pt}\isafree{jV}\ {\isadigit{0}}{\isacharparenright}{\kern0pt}\ {\isacharparenleft}{\kern0pt}\isafree{jlT}\ \isavar{A}{\isacharparenright}{\kern0pt}\isasep\isanewline%
}%
\SNIP{Hybrids-Paper-Statements:thm:gml-s-general-2}{%
\isaconst{gml{\isacharunderscore}{\kern0pt}Ty}\ \isavar{{\isasymGamma}}\ \isavar{A}\ {\isasymLongrightarrow}\ \isaconst{gml{\isacharunderscore}{\kern0pt}TyEq}\ \isavar{{\isasymGamma}}\ \isavar{A}\ \isavar{A}\isasep\isanewline%
}%
\SNIP{Hybrids-Paper-Statements:thm:gml-s-general-3}{%
\isaconst{gml{\isacharunderscore}{\kern0pt}TyEq}\ \isavar{{\isasymGamma}}\ \isavar{A}\ \isavar{B}\ {\isasymLongrightarrow}\ \isaconst{gml{\isacharunderscore}{\kern0pt}TyEq}\ \isavar{{\isasymGamma}}\ \isavar{B}\ \isavar{A}\isasep\isanewline%
}%
\SNIP{Hybrids-Paper-Statements:thm:gml-s-general-4}{%
{\isasymlbrakk}\isaconst{gml{\isacharunderscore}{\kern0pt}TyEq}\ \isavar{{\isasymGamma}}\ \isavar{A}\ \isavar{B}{\isacharsemicolon}{\kern0pt}\ \isaconst{gml{\isacharunderscore}{\kern0pt}TyEq}\ \isavar{{\isasymGamma}}\ \isavar{B}\ \isavar{C}{\isasymrbrakk}\ {\isasymLongrightarrow}\ \isaconst{gml{\isacharunderscore}{\kern0pt}TyEq}\ \isavar{{\isasymGamma}}\ \isavar{A}\ \isavar{C}\isasep\isanewline%
}%
\SNIP{Hybrids-Paper-Statements:thm:gml-s-general-5}{%
\isaconst{gml{\isacharunderscore}{\kern0pt}El}\ \isavar{{\isasymGamma}}\ \isavar{a}\ \isavar{A}\ {\isasymLongrightarrow}\ \isaconst{gml{\isacharunderscore}{\kern0pt}ElEq}\ \isavar{{\isasymGamma}}\ \isavar{a}\ \isavar{a}\ \isavar{A}\isasep\isanewline%
}%
\SNIP{Hybrids-Paper-Statements:thm:gml-s-general-6}{%
\isaconst{gml{\isacharunderscore}{\kern0pt}ElEq}\ \isavar{{\isasymGamma}}\ \isavar{a}\ \isavar{b}\ \isavar{A}\ {\isasymLongrightarrow}\ \isaconst{gml{\isacharunderscore}{\kern0pt}ElEq}\ \isavar{{\isasymGamma}}\ \isavar{b}\ \isavar{a}\ \isavar{A}\isasep\isanewline%
}%
\SNIP{Hybrids-Paper-Statements:thm:gml-s-general-7}{%
{\isasymlbrakk}\isaconst{gml{\isacharunderscore}{\kern0pt}ElEq}\ \isavar{{\isasymGamma}}\ \isavar{a}\ \isavar{b}\ \isavar{A}{\isacharsemicolon}{\kern0pt}\ \isaconst{gml{\isacharunderscore}{\kern0pt}ElEq}\ \isavar{{\isasymGamma}}\ \isavar{b}\ \isavar{c}\ \isavar{A}{\isasymrbrakk}\ {\isasymLongrightarrow}\ \isaconst{gml{\isacharunderscore}{\kern0pt}ElEq}\ \isavar{{\isasymGamma}}\ \isavar{a}\ \isavar{c}\ \isavar{A}\isasep\isanewline%
}%
\SNIP{Hybrids-Paper-Statements:thm:gml-s-general-8}{%
{\isasymlbrakk}\isaconst{gml{\isacharunderscore}{\kern0pt}El}\ \isavar{{\isasymGamma}}\ \isavar{a}\ \isavar{A}{\isacharsemicolon}{\kern0pt}\ \isaconst{gml{\isacharunderscore}{\kern0pt}TyEq}\ \isavar{{\isasymGamma}}\ \isavar{A}\ \isavar{B}{\isasymrbrakk}\ {\isasymLongrightarrow}\ \isaconst{gml{\isacharunderscore}{\kern0pt}El}\ \isavar{{\isasymGamma}}\ \isavar{a}\ \isavar{B}\isasep\isanewline%
}%
\SNIP{Hybrids-Paper-Statements:thm:gml-s-general-9}{%
{\isasymlbrakk}\isaconst{gml{\isacharunderscore}{\kern0pt}ElEq}\ \isavar{{\isasymGamma}}\ \isavar{a}\ \isavar{b}\ \isavar{A}{\isacharsemicolon}{\kern0pt}\ \isaconst{gml{\isacharunderscore}{\kern0pt}TyEq}\ \isavar{{\isasymGamma}}\ \isavar{A}\ \isavar{B}{\isasymrbrakk}\ {\isasymLongrightarrow}\ \isaconst{gml{\isacharunderscore}{\kern0pt}ElEq}\ \isavar{{\isasymGamma}}\ \isavar{a}\ \isavar{b}\ \isavar{B}\isasep\isanewline%
}%
\SNIP{Hybrids-Paper-Statements:thm:gml-s-general-10}{%
\isaconst{gml{\isacharunderscore}{\kern0pt}Mor}\ \isavar{{\isasymDelta}}\ \isavar{{\isasymsigma}}\ {\isacharbrackleft}{\kern0pt}{\isacharbrackright}{\kern0pt}\isasep\isanewline%
}%
\SNIP{Hybrids-Paper-Statements:thm:gml-s-general-11}{%
\isaconst{gml{\isacharunderscore}{\kern0pt}Mor}\ \isavar{{\isasymGamma}}\ \isafree{jV}\ \isavar{{\isasymGamma}}\isasep\isanewline%
}%
\SNIP{Hybrids-Paper-Statements:thm:gml-s-general-12}{%
\isaconst{gml{\isacharunderscore}{\kern0pt}Ty}\ \isavar{{\isasymDelta}}\ \isavar{B}\ {\isasymLongrightarrow}\ \isaconst{gml{\isacharunderscore}{\kern0pt}Mor}\ {\isacharparenleft}{\kern0pt}\isavar{B}\ {\isacharhash}{\kern0pt}\ \isavar{{\isasymDelta}}{\isacharparenright}{\kern0pt}\ {\isacharparenleft}{\kern0pt}{\isasymlambda}\isabound{i}{\isachardot}{\kern0pt}\ \isafree{jV}\ {\isacharparenleft}{\kern0pt}\isaconst{Suc}\ \isabound{i}{\isacharparenright}{\kern0pt}{\isacharparenright}{\kern0pt}\ \isavar{{\isasymDelta}}\isasep\isanewline%
}%
\SNIP{Hybrids-Paper-Statements:thm:gml-s-general-13}{%
{\isasymlbrakk}\isaconst{gml{\isacharunderscore}{\kern0pt}Mor}\ \isavar{{\isasymDelta}}\ \isavar{{\isasymsigma}}\ \isavar{{\isasymGamma}}{\isacharsemicolon}{\kern0pt}\ \isaconst{gml{\isacharunderscore}{\kern0pt}El}\ \isavar{{\isasymDelta}}\ \isavar{a}\ {\isacharparenleft}{\kern0pt}\isafree{jsT}\ \isavar{{\isasymsigma}}\ \isavar{A}{\isacharparenright}{\kern0pt}{\isasymrbrakk}\ {\isasymLongrightarrow}\ \isaconst{gml{\isacharunderscore}{\kern0pt}Mor}\ \isavar{{\isasymDelta}}\ {\isacharparenleft}{\kern0pt}\isaconst{case{\isacharunderscore}{\kern0pt}nat}\ \isavar{a}\ \isavar{{\isasymsigma}}{\isacharparenright}{\kern0pt}\ {\isacharparenleft}{\kern0pt}\isavar{A}\ {\isacharhash}{\kern0pt}\ \isavar{{\isasymGamma}}{\isacharparenright}{\kern0pt}\isasep\isanewline%
}%
\SNIP{Hybrids-Paper-Statements:thm:gml-s-general-14}{%
{\isasymlbrakk}\isaconst{gml{\isacharunderscore}{\kern0pt}Mor}\ \isavar{{\isasymDelta}}\ \isavar{{\isasymsigma}}\ \isavar{{\isasymGamma}}{\isacharsemicolon}{\kern0pt}\ \isaconst{gml{\isacharunderscore}{\kern0pt}Mor}\ \isavar{{\isasymTheta}}\ \isavar{{\isasymrho}}\ \isavar{{\isasymDelta}}{\isasymrbrakk}\ {\isasymLongrightarrow}\ \isaconst{gml{\isacharunderscore}{\kern0pt}Mor}\ \isavar{{\isasymTheta}}\ {\isacharparenleft}{\kern0pt}{\isasymlambda}\isabound{i}{\isachardot}{\kern0pt}\ \isafree{jsO}\ \isavar{{\isasymrho}}\ {\isacharparenleft}{\kern0pt}\isavar{{\isasymsigma}}\ \isabound{i}{\isacharparenright}{\kern0pt}{\isacharparenright}{\kern0pt}\ \isavar{{\isasymGamma}}\isasep\isanewline%
}%
\SNIP{Hybrids-Paper-Statements:thm:gml-s-general-15}{%
{\isasymlbrakk}\isaconst{gml{\isacharunderscore}{\kern0pt}Ty}\ \isavar{{\isasymGamma}}\ \isavar{A}{\isacharsemicolon}{\kern0pt}\ \isaconst{gml{\isacharunderscore}{\kern0pt}Mor}\ \isavar{{\isasymDelta}}\ \isavar{{\isasymsigma}}\ \isavar{{\isasymGamma}}{\isasymrbrakk}\ {\isasymLongrightarrow}\ \isaconst{gml{\isacharunderscore}{\kern0pt}Ty}\ \isavar{{\isasymDelta}}\ {\isacharparenleft}{\kern0pt}\isafree{jsT}\ \isavar{{\isasymsigma}}\ \isavar{A}{\isacharparenright}{\kern0pt}\isasep\isanewline%
}%
\SNIP{Hybrids-Paper-Statements:thm:gml-s-general-16}{%
{\isasymlbrakk}\isaconst{gml{\isacharunderscore}{\kern0pt}TyEq}\ \isavar{{\isasymGamma}}\ \isavar{A}\ \isavar{B}{\isacharsemicolon}{\kern0pt}\ \isaconst{gml{\isacharunderscore}{\kern0pt}Mor}\ \isavar{{\isasymDelta}}\ \isavar{{\isasymsigma}}\ \isavar{{\isasymGamma}}{\isasymrbrakk}\ {\isasymLongrightarrow}\ \isaconst{gml{\isacharunderscore}{\kern0pt}TyEq}\ \isavar{{\isasymDelta}}\ {\isacharparenleft}{\kern0pt}\isafree{jsT}\ \isavar{{\isasymsigma}}\ \isavar{A}{\isacharparenright}{\kern0pt}\ {\isacharparenleft}{\kern0pt}\isafree{jsT}\ \isavar{{\isasymsigma}}\ \isavar{B}{\isacharparenright}{\kern0pt}\isasep\isanewline%
}%
\SNIP{Hybrids-Paper-Statements:thm:gml-s-general-17}{%
{\isasymlbrakk}\isaconst{gml{\isacharunderscore}{\kern0pt}El}\ \isavar{{\isasymGamma}}\ \isavar{a}\ \isavar{A}{\isacharsemicolon}{\kern0pt}\ \isaconst{gml{\isacharunderscore}{\kern0pt}Mor}\ \isavar{{\isasymDelta}}\ \isavar{{\isasymsigma}}\ \isavar{{\isasymGamma}}{\isasymrbrakk}\ {\isasymLongrightarrow}\ \isaconst{gml{\isacharunderscore}{\kern0pt}El}\ \isavar{{\isasymDelta}}\ {\isacharparenleft}{\kern0pt}\isafree{jsO}\ \isavar{{\isasymsigma}}\ \isavar{a}{\isacharparenright}{\kern0pt}\ {\isacharparenleft}{\kern0pt}\isafree{jsT}\ \isavar{{\isasymsigma}}\ \isavar{A}{\isacharparenright}{\kern0pt}\isasep\isanewline%
}%
\SNIP{Hybrids-Paper-Statements:thm:gml-s-general-18}{%
{\isasymlbrakk}\isaconst{gml{\isacharunderscore}{\kern0pt}ElEq}\ \isavar{{\isasymGamma}}\ \isavar{a}\ \isavar{b}\ \isavar{A}{\isacharsemicolon}{\kern0pt}\ \isaconst{gml{\isacharunderscore}{\kern0pt}Mor}\ \isavar{{\isasymDelta}}\ \isavar{{\isasymsigma}}\ \isavar{{\isasymGamma}}{\isasymrbrakk}\ {\isasymLongrightarrow}\ \isaconst{gml{\isacharunderscore}{\kern0pt}ElEq}\ \isavar{{\isasymDelta}}\ {\isacharparenleft}{\kern0pt}\isafree{jsO}\ \isavar{{\isasymsigma}}\ \isavar{a}{\isacharparenright}{\kern0pt}\ {\isacharparenleft}{\kern0pt}\isafree{jsO}\ \isavar{{\isasymsigma}}\ \isavar{b}{\isacharparenright}{\kern0pt}\ {\isacharparenleft}{\kern0pt}\isafree{jsT}\ \isavar{{\isasymsigma}}\ \isavar{A}{\isacharparenright}{\kern0pt}\isasep\isanewline%
}%
\SNIP{Hybrids-Paper-Statements:thm:gml-s-general-19}{%
{\isasymlbrakk}\isaconst{gml{\isacharunderscore}{\kern0pt}ElEq}\ \isavar{{\isasymGamma}}\ \isavar{a}\ \isavar{a{\isacharprime}{\kern0pt}}\ \isavar{A}{\isacharsemicolon}{\kern0pt}\ \isaconst{gml{\isacharunderscore}{\kern0pt}Ty}\ {\isacharparenleft}{\kern0pt}\isavar{A}\ {\isacharhash}{\kern0pt}\ \isavar{{\isasymGamma}}{\isacharparenright}{\kern0pt}\ \isavar{B}{\isasymrbrakk}\ {\isasymLongrightarrow}\ \isaconst{gml{\isacharunderscore}{\kern0pt}TyEq}\ \isavar{{\isasymGamma}}\ {\isacharparenleft}{\kern0pt}\isafree{jiT}\ \isavar{a}\ \isavar{B}{\isacharparenright}{\kern0pt}\ {\isacharparenleft}{\kern0pt}\isafree{jiT}\ \isavar{a{\isacharprime}{\kern0pt}}\ \isavar{B}{\isacharparenright}{\kern0pt}\isasep\isanewline%
}%
\SNIP{Hybrids-Paper-Statements:thm:gml-s-general-20}{%
{\isasymlbrakk}\isaconst{gml{\isacharunderscore}{\kern0pt}ElEq}\ \isavar{{\isasymGamma}}\ \isavar{a}\ \isavar{a{\isacharprime}{\kern0pt}}\ \isavar{A}{\isacharsemicolon}{\kern0pt}\ \isaconst{gml{\isacharunderscore}{\kern0pt}El}\ {\isacharparenleft}{\kern0pt}\isavar{A}\ {\isacharhash}{\kern0pt}\ \isavar{{\isasymGamma}}{\isacharparenright}{\kern0pt}\ \isavar{b}\ \isavar{B}{\isasymrbrakk}\ {\isasymLongrightarrow}\ \isaconst{gml{\isacharunderscore}{\kern0pt}ElEq}\ \isavar{{\isasymGamma}}\ {\isacharparenleft}{\kern0pt}\isafree{jiO}\ \isavar{a}\ \isavar{b}{\isacharparenright}{\kern0pt}\ {\isacharparenleft}{\kern0pt}\isafree{jiO}\ \isavar{a{\isacharprime}{\kern0pt}}\ \isavar{b}{\isacharparenright}{\kern0pt}\ {\isacharparenleft}{\kern0pt}\isafree{jiT}\ \isavar{a}\ \isavar{B}{\isacharparenright}{\kern0pt}\isasep\isanewline%
}%
\SNIP{Hybrids-Paper-Statements:thm:gml-s-general-21}{%
{\isasymlbrakk}\isaconst{gml{\isacharunderscore}{\kern0pt}Ty}\ \isavar{{\isasymGamma}}\ \isavar{B}{\isacharsemicolon}{\kern0pt}\ \isavar{k}\ {\isasymle}\ \isaconst{length}\ \isavar{{\isasymGamma}}{\isacharsemicolon}{\kern0pt}\ \isaconst{gml{\isacharunderscore}{\kern0pt}Mor}\ \isavar{{\isasymDelta}}\ {\isacharparenleft}{\kern0pt}{\isasymlambda}\isabound{i}{\isachardot}{\kern0pt}\ \isavar{{\isasymsigma}}\ {\isacharparenleft}{\kern0pt}\isavar{k}\ {\isacharplus}{\kern0pt}\ \isabound{i}{\isacharparenright}{\kern0pt}{\isacharparenright}{\kern0pt}\ {\isacharparenleft}{\kern0pt}\isaconst{drop}\ \isavar{k}\ \isavar{{\isasymGamma}}{\isacharparenright}{\kern0pt}{\isacharsemicolon}{\kern0pt}\ {\isasymAnd}\isabound{i}{\isachardot}{\kern0pt}\ \isaconst{Suc}\ \isabound{i}\ {\isacharless}{\kern0pt}\ \isavar{k}\ {\isasymLongrightarrow}\ \isaconst{gml{\isacharunderscore}{\kern0pt}Ty}\ {\isacharparenleft}{\kern0pt}\isaconst{drop}\ {\isacharparenleft}{\kern0pt}\isaconst{Suc}\ \isabound{i}{\isacharparenright}{\kern0pt}\ \isavar{{\isasymGamma}}{\isacharparenright}{\kern0pt}\ {\isacharparenleft}{\kern0pt}\isavar{{\isasymGamma}}\ {\isacharbang}{\kern0pt}\ \isabound{i}{\isacharparenright}{\kern0pt}{\isacharsemicolon}{\kern0pt}\ {\isasymAnd}\isabound{i}{\isachardot}{\kern0pt}\ \isabound{i}\ {\isacharless}{\kern0pt}\ \isavar{k}\ {\isasymLongrightarrow}\ \isaconst{gml{\isacharunderscore}{\kern0pt}ElEq}\ \isavar{{\isasymDelta}}\ {\isacharparenleft}{\kern0pt}\isavar{{\isasymsigma}}\ \isabound{i}{\isacharparenright}{\kern0pt}\ {\isacharparenleft}{\kern0pt}\isavar{{\isasymsigma}{\isacharprime}{\kern0pt}}\ \isabound{i}{\isacharparenright}{\kern0pt}\ {\isacharparenleft}{\kern0pt}\isafree{jsT}\ {\isacharparenleft}{\kern0pt}{\isasymlambda}\isabound{j}{\isachardot}{\kern0pt}\ \isavar{{\isasymsigma}}\ {\isacharparenleft}{\kern0pt}\isaconst{Suc}\ {\isacharparenleft}{\kern0pt}\isabound{i}\ {\isacharplus}{\kern0pt}\ \isabound{j}{\isacharparenright}{\kern0pt}{\isacharparenright}{\kern0pt}{\isacharparenright}{\kern0pt}\ {\isacharparenleft}{\kern0pt}\isavar{{\isasymGamma}}\ {\isacharbang}{\kern0pt}\ \isabound{i}{\isacharparenright}{\kern0pt}{\isacharparenright}{\kern0pt}{\isacharsemicolon}{\kern0pt}\ {\isasymAnd}\isabound{i}{\isachardot}{\kern0pt}\ \isavar{k}\ {\isasymle}\ \isabound{i}\ {\isasymLongrightarrow}\ \isavar{{\isasymsigma}{\isacharprime}{\kern0pt}}\ \isabound{i}\ {\isacharequal}{\kern0pt}\ \isavar{{\isasymsigma}}\ \isabound{i}{\isasymrbrakk}\ {\isasymLongrightarrow}\ \isaconst{gml{\isacharunderscore}{\kern0pt}TyEq}\ \isavar{{\isasymDelta}}\ {\isacharparenleft}{\kern0pt}\isafree{jsT}\ \isavar{{\isasymsigma}}\ \isavar{B}{\isacharparenright}{\kern0pt}\ {\isacharparenleft}{\kern0pt}\isafree{jsT}\ \isavar{{\isasymsigma}{\isacharprime}{\kern0pt}}\ \isavar{B}{\isacharparenright}{\kern0pt}\isasep\isanewline%
}%
\SNIP{Hybrids-Paper-Statements:thm:gml-s-general-22}{%
{\isasymlbrakk}\isaconst{gml{\isacharunderscore}{\kern0pt}El}\ \isavar{{\isasymGamma}}\ \isavar{b}\ \isavar{B}{\isacharsemicolon}{\kern0pt}\ \isavar{k}\ {\isasymle}\ \isaconst{length}\ \isavar{{\isasymGamma}}{\isacharsemicolon}{\kern0pt}\ \isaconst{gml{\isacharunderscore}{\kern0pt}Mor}\ \isavar{{\isasymDelta}}\ {\isacharparenleft}{\kern0pt}{\isasymlambda}\isabound{i}{\isachardot}{\kern0pt}\ \isavar{{\isasymsigma}}\ {\isacharparenleft}{\kern0pt}\isavar{k}\ {\isacharplus}{\kern0pt}\ \isabound{i}{\isacharparenright}{\kern0pt}{\isacharparenright}{\kern0pt}\ {\isacharparenleft}{\kern0pt}\isaconst{drop}\ \isavar{k}\ \isavar{{\isasymGamma}}{\isacharparenright}{\kern0pt}{\isacharsemicolon}{\kern0pt}\ {\isasymAnd}\isabound{i}{\isachardot}{\kern0pt}\ \isaconst{Suc}\ \isabound{i}\ {\isacharless}{\kern0pt}\ \isavar{k}\ {\isasymLongrightarrow}\ \isaconst{gml{\isacharunderscore}{\kern0pt}Ty}\ {\isacharparenleft}{\kern0pt}\isaconst{drop}\ {\isacharparenleft}{\kern0pt}\isaconst{Suc}\ \isabound{i}{\isacharparenright}{\kern0pt}\ \isavar{{\isasymGamma}}{\isacharparenright}{\kern0pt}\ {\isacharparenleft}{\kern0pt}\isavar{{\isasymGamma}}\ {\isacharbang}{\kern0pt}\ \isabound{i}{\isacharparenright}{\kern0pt}{\isacharsemicolon}{\kern0pt}\ {\isasymAnd}\isabound{i}{\isachardot}{\kern0pt}\ \isabound{i}\ {\isacharless}{\kern0pt}\ \isavar{k}\ {\isasymLongrightarrow}\ \isaconst{gml{\isacharunderscore}{\kern0pt}ElEq}\ \isavar{{\isasymDelta}}\ {\isacharparenleft}{\kern0pt}\isavar{{\isasymsigma}}\ \isabound{i}{\isacharparenright}{\kern0pt}\ {\isacharparenleft}{\kern0pt}\isavar{{\isasymsigma}{\isacharprime}{\kern0pt}}\ \isabound{i}{\isacharparenright}{\kern0pt}\ {\isacharparenleft}{\kern0pt}\isafree{jsT}\ {\isacharparenleft}{\kern0pt}{\isasymlambda}\isabound{j}{\isachardot}{\kern0pt}\ \isavar{{\isasymsigma}}\ {\isacharparenleft}{\kern0pt}\isaconst{Suc}\ {\isacharparenleft}{\kern0pt}\isabound{i}\ {\isacharplus}{\kern0pt}\ \isabound{j}{\isacharparenright}{\kern0pt}{\isacharparenright}{\kern0pt}{\isacharparenright}{\kern0pt}\ {\isacharparenleft}{\kern0pt}\isavar{{\isasymGamma}}\ {\isacharbang}{\kern0pt}\ \isabound{i}{\isacharparenright}{\kern0pt}{\isacharparenright}{\kern0pt}{\isacharsemicolon}{\kern0pt}\ {\isasymAnd}\isabound{i}{\isachardot}{\kern0pt}\ \isavar{k}\ {\isasymle}\ \isabound{i}\ {\isasymLongrightarrow}\ \isavar{{\isasymsigma}{\isacharprime}{\kern0pt}}\ \isabound{i}\ {\isacharequal}{\kern0pt}\ \isavar{{\isasymsigma}}\ \isabound{i}{\isasymrbrakk}\ {\isasymLongrightarrow}\ \isaconst{gml{\isacharunderscore}{\kern0pt}ElEq}\ \isavar{{\isasymDelta}}\ {\isacharparenleft}{\kern0pt}\isafree{jsO}\ \isavar{{\isasymsigma}}\ \isavar{b}{\isacharparenright}{\kern0pt}\ {\isacharparenleft}{\kern0pt}\isafree{jsO}\ \isavar{{\isasymsigma}{\isacharprime}{\kern0pt}}\ \isavar{b}{\isacharparenright}{\kern0pt}\ {\isacharparenleft}{\kern0pt}\isafree{jsT}\ \isavar{{\isasymsigma}}\ \isavar{B}{\isacharparenright}{\kern0pt}}%
}%
\SNIP{Hybrids-Paper-Statements:thm:gml-ElS-0}{%
\isakeywordONE{thm}\isamarkupfalse%
\ gml{\isacharunderscore}{\kern0pt}ElS%
\isanewline%
}%
\SNIP{Hybrids-Paper-Statements:thm:gml-ElS-1}{%
\isa{{\isasymlbrakk}\isaconst{gml{\isacharunderscore}{\kern0pt}El}\ \isavar{{\isasymGamma}}\ \isavar{a}\ \isavar{A}{\isacharsemicolon}{\kern0pt}\ \isaconst{gml{\isacharunderscore}{\kern0pt}ok}\ \isavar{{\isasymDelta}}\ \isavar{{\isasymtau}}\ \isavar{{\isasymGamma}}{\isasymrbrakk}\ {\isasymLongrightarrow}\ \isavar{{\isasymDelta}}\ {\isasymturnstile}\ \isafree{sS}\ {\isacharparenleft}{\kern0pt}\isafree{cO}\ \isavar{{\isasymtau}}\ \isafree{gU}\ \isavar{a}{\isacharparenright}{\kern0pt}}%
}%
\SNIP{Hybrids-Paper-Statements:thm:gml-fam2-M-0}{%
\isakeywordONE{thm}\isamarkupfalse%
\ gml{\isacharunderscore}{\kern0pt}fam{\isadigit{2}}{\isacharunderscore}{\kern0pt}M%
\isanewline%
}%
\SNIP{Hybrids-Paper-Statements:thm:gml-fam2-M-1}{%
\isa{{\isasymlbrakk}\isaconst{gml{\isacharunderscore}{\kern0pt}El}\ {\isacharparenleft}{\kern0pt}\isavar{B}\ {\isacharhash}{\kern0pt}\ \isavar{A}\ {\isacharhash}{\kern0pt}\ \isavar{{\isasymGamma}}{\isacharparenright}{\kern0pt}\ \isavar{d}\ \isavar{D}{\isacharsemicolon}{\kern0pt}\ \isaconst{gml{\isacharunderscore}{\kern0pt}ok}\ \isavar{{\isasymDelta}}\ \isavar{{\isasymtau}}\ \isavar{{\isasymGamma}}{\isacharsemicolon}{\kern0pt}\ \isaconst{wfcW}\ \isafree{W}\ \isavar{{\isasymDelta}{\isacharprime}{\kern0pt}}{\isacharsemicolon}{\kern0pt}\ {\isasymAnd}\isabound{{\isasymphi}}{\isachardot}{\kern0pt}\ \isavar{{\isasymDelta}}\ {\isasymturnstile}\ \isabound{{\isasymphi}}\ {\isasymLongrightarrow}\ \isavar{{\isasymDelta}{\isacharprime}{\kern0pt}}\ {\isasymturnstile}\ \isabound{{\isasymphi}}{\isacharsemicolon}{\kern0pt}\ \isavar{{\isasymDelta}{\isacharprime}{\kern0pt}}\ {\isasymturnstile}\ \isafree{sS}\ \isavar{x}{\isacharsemicolon}{\kern0pt}\ \isavar{{\isasymDelta}{\isacharprime}{\kern0pt}}\ {\isasymturnstile}\ \isafree{sMem}\ \isavar{x}\ {\isacharparenleft}{\kern0pt}\isafree{cT}\ \isavar{{\isasymtau}}\ \isafree{gU}\ \isavar{A}{\isacharparenright}{\kern0pt}{\isacharsemicolon}{\kern0pt}\ \isavar{{\isasymDelta}{\isacharprime}{\kern0pt}}\ {\isasymturnstile}\ \isafree{sS}\ \isavar{y}{\isacharsemicolon}{\kern0pt}\ \isavar{{\isasymDelta}{\isacharprime}{\kern0pt}}\ {\isasymturnstile}\ \isafree{sMem}\ \isavar{y}\ {\isacharparenleft}{\kern0pt}\isaconst{bsub}\ \isavar{x}\ {\isacharparenleft}{\kern0pt}\isafree{cT}\ {\isacharparenleft}{\kern0pt}\isaconst{subf{\isacharunderscore}{\kern0pt}lift}\ {\isadigit{0}}\ {\isacharparenleft}{\kern0pt}\isaconst{Suc}\ {\isadigit{0}}{\isacharparenright}{\kern0pt}\ \isavar{{\isasymtau}}{\isacharparenright}{\kern0pt}\ {\isacharparenleft}{\kern0pt}\isaconst{lift}\ {\isadigit{0}}\ {\isacharparenleft}{\kern0pt}\isaconst{Suc}\ {\isadigit{0}}{\isacharparenright}{\kern0pt}\ \isafree{gU}{\isacharparenright}{\kern0pt}\ \isavar{B}{\isacharparenright}{\kern0pt}{\isacharparenright}{\kern0pt}{\isasymrbrakk}\ {\isasymLongrightarrow}\ \isavar{{\isasymDelta}{\isacharprime}{\kern0pt}}\ {\isasymturnstile}\ \isafree{sMem}\ {\isacharparenleft}{\kern0pt}\isaconst{gml{\isacharunderscore}{\kern0pt}s{\isadigit{2}}}\ {\isacharparenleft}{\kern0pt}\isafree{cO}\ {\isacharparenleft}{\kern0pt}\isaconst{subf{\isacharunderscore}{\kern0pt}lift}\ {\isadigit{0}}\ {\isacharparenleft}{\kern0pt}\isaconst{Suc}\ {\isacharparenleft}{\kern0pt}\isaconst{Suc}\ {\isadigit{0}}{\isacharparenright}{\kern0pt}{\isacharparenright}{\kern0pt}\ \isavar{{\isasymtau}}{\isacharparenright}{\kern0pt}\ {\isacharparenleft}{\kern0pt}\isaconst{lift}\ {\isadigit{0}}\ {\isacharparenleft}{\kern0pt}\isaconst{Suc}\ {\isacharparenleft}{\kern0pt}\isaconst{Suc}\ {\isadigit{0}}{\isacharparenright}{\kern0pt}{\isacharparenright}{\kern0pt}\ \isafree{gU}{\isacharparenright}{\kern0pt}\ \isavar{d}{\isacharparenright}{\kern0pt}\ \isavar{x}\ \isavar{y}{\isacharparenright}{\kern0pt}\ {\isacharparenleft}{\kern0pt}\isafree{cT}\ {\isacharparenleft}{\kern0pt}\isaconst{case{\isacharunderscore}{\kern0pt}nat}\ \isavar{y}\ {\isacharparenleft}{\kern0pt}\isaconst{case{\isacharunderscore}{\kern0pt}nat}\ \isavar{x}\ \isavar{{\isasymtau}}{\isacharparenright}{\kern0pt}{\isacharparenright}{\kern0pt}\ \isafree{gU}\ \isavar{D}{\isacharparenright}{\kern0pt}}%
}%
\SNIP{Hybrids-Paper-Statements:thm:gml-famT-Eq-0}{%
\isakeywordONE{thm}\isamarkupfalse%
\ gml{\isacharunderscore}{\kern0pt}famT{\isacharunderscore}{\kern0pt}Eq%
\isanewline%
}%
\SNIP{Hybrids-Paper-Statements:thm:gml-famT-Eq-1}{%
\isa{{\isasymlbrakk}\isaconst{gml{\isacharunderscore}{\kern0pt}TyEq}\ {\isacharparenleft}{\kern0pt}\isavar{A}\ {\isacharhash}{\kern0pt}\ \isavar{{\isasymGamma}}{\isacharparenright}{\kern0pt}\ \isavar{B}\ \isavar{B{\isacharprime}{\kern0pt}}{\isacharsemicolon}{\kern0pt}\ \isaconst{gml{\isacharunderscore}{\kern0pt}ok}\ \isavar{{\isasymDelta}}\ \isavar{{\isasymtau}}\ \isavar{{\isasymGamma}}{\isacharsemicolon}{\kern0pt}\ \isaconst{wfcW}\ \isafree{W}\ \isavar{{\isasymDelta}{\isacharprime}{\kern0pt}}{\isacharsemicolon}{\kern0pt}\ {\isasymAnd}\isabound{{\isasymphi}}{\isachardot}{\kern0pt}\ \isavar{{\isasymDelta}}\ {\isasymturnstile}\ \isabound{{\isasymphi}}\ {\isasymLongrightarrow}\ \isavar{{\isasymDelta}{\isacharprime}{\kern0pt}}\ {\isasymturnstile}\ \isabound{{\isasymphi}}{\isacharsemicolon}{\kern0pt}\ \isavar{{\isasymDelta}{\isacharprime}{\kern0pt}}\ {\isasymturnstile}\ \isafree{sS}\ \isavar{x}{\isacharsemicolon}{\kern0pt}\ \isavar{{\isasymDelta}{\isacharprime}{\kern0pt}}\ {\isasymturnstile}\ \isafree{sMem}\ \isavar{x}\ {\isacharparenleft}{\kern0pt}\isafree{cT}\ \isavar{{\isasymtau}}\ \isafree{gU}\ \isavar{A}{\isacharparenright}{\kern0pt}{\isasymrbrakk}\ {\isasymLongrightarrow}\ \isavar{{\isasymDelta}{\isacharprime}{\kern0pt}}\ {\isasymturnstile}\ \isafree{sEq}\ {\isacharparenleft}{\kern0pt}\isaconst{bsub}\ \isavar{x}\ {\isacharparenleft}{\kern0pt}\isafree{cT}\ {\isacharparenleft}{\kern0pt}\isaconst{subf{\isacharunderscore}{\kern0pt}lift}\ {\isadigit{0}}\ {\isacharparenleft}{\kern0pt}\isaconst{Suc}\ {\isadigit{0}}{\isacharparenright}{\kern0pt}\ \isavar{{\isasymtau}}{\isacharparenright}{\kern0pt}\ {\isacharparenleft}{\kern0pt}\isaconst{lift}\ {\isadigit{0}}\ {\isacharparenleft}{\kern0pt}\isaconst{Suc}\ {\isadigit{0}}{\isacharparenright}{\kern0pt}\ \isafree{gU}{\isacharparenright}{\kern0pt}\ \isavar{B}{\isacharparenright}{\kern0pt}{\isacharparenright}{\kern0pt}\ {\isacharparenleft}{\kern0pt}\isaconst{bsub}\ \isavar{x}\ {\isacharparenleft}{\kern0pt}\isafree{cT}\ {\isacharparenleft}{\kern0pt}\isaconst{subf{\isacharunderscore}{\kern0pt}lift}\ {\isadigit{0}}\ {\isacharparenleft}{\kern0pt}\isaconst{Suc}\ {\isadigit{0}}{\isacharparenright}{\kern0pt}\ \isavar{{\isasymtau}}{\isacharparenright}{\kern0pt}\ {\isacharparenleft}{\kern0pt}\isaconst{lift}\ {\isadigit{0}}\ {\isacharparenleft}{\kern0pt}\isaconst{Suc}\ {\isadigit{0}}{\isacharparenright}{\kern0pt}\ \isafree{gU}{\isacharparenright}{\kern0pt}\ \isavar{B{\isacharprime}{\kern0pt}}{\isacharparenright}{\kern0pt}{\isacharparenright}{\kern0pt}}%
}%
\SNIP{Hybrids-Paper-Statements:thm:gml-fam-Eq-0}{%
\isakeywordONE{thm}\isamarkupfalse%
\ gml{\isacharunderscore}{\kern0pt}fam{\isacharunderscore}{\kern0pt}Eq%
\isanewline%
}%
\SNIP{Hybrids-Paper-Statements:thm:gml-fam-Eq-1}{%
\isa{{\isasymlbrakk}\isaconst{gml{\isacharunderscore}{\kern0pt}ElEq}\ {\isacharparenleft}{\kern0pt}\isavar{A}\ {\isacharhash}{\kern0pt}\ \isavar{{\isasymGamma}}{\isacharparenright}{\kern0pt}\ \isavar{b}\ \isavar{b{\isacharprime}{\kern0pt}}\ \isavar{B}{\isacharsemicolon}{\kern0pt}\ \isaconst{gml{\isacharunderscore}{\kern0pt}ok}\ \isavar{{\isasymDelta}}\ \isavar{{\isasymtau}}\ \isavar{{\isasymGamma}}{\isacharsemicolon}{\kern0pt}\ \isaconst{wfcW}\ \isafree{W}\ \isavar{{\isasymDelta}{\isacharprime}{\kern0pt}}{\isacharsemicolon}{\kern0pt}\ {\isasymAnd}\isabound{{\isasymphi}}{\isachardot}{\kern0pt}\ \isavar{{\isasymDelta}}\ {\isasymturnstile}\ \isabound{{\isasymphi}}\ {\isasymLongrightarrow}\ \isavar{{\isasymDelta}{\isacharprime}{\kern0pt}}\ {\isasymturnstile}\ \isabound{{\isasymphi}}{\isacharsemicolon}{\kern0pt}\ \isavar{{\isasymDelta}{\isacharprime}{\kern0pt}}\ {\isasymturnstile}\ \isafree{sS}\ \isavar{x}{\isacharsemicolon}{\kern0pt}\ \isavar{{\isasymDelta}{\isacharprime}{\kern0pt}}\ {\isasymturnstile}\ \isafree{sMem}\ \isavar{x}\ {\isacharparenleft}{\kern0pt}\isafree{cT}\ \isavar{{\isasymtau}}\ \isafree{gU}\ \isavar{A}{\isacharparenright}{\kern0pt}{\isasymrbrakk}\ {\isasymLongrightarrow}\ \isavar{{\isasymDelta}{\isacharprime}{\kern0pt}}\ {\isasymturnstile}\ \isafree{sEq}\ {\isacharparenleft}{\kern0pt}\isaconst{bsub}\ \isavar{x}\ {\isacharparenleft}{\kern0pt}\isafree{cO}\ {\isacharparenleft}{\kern0pt}\isaconst{subf{\isacharunderscore}{\kern0pt}lift}\ {\isadigit{0}}\ {\isacharparenleft}{\kern0pt}\isaconst{Suc}\ {\isadigit{0}}{\isacharparenright}{\kern0pt}\ \isavar{{\isasymtau}}{\isacharparenright}{\kern0pt}\ {\isacharparenleft}{\kern0pt}\isaconst{lift}\ {\isadigit{0}}\ {\isacharparenleft}{\kern0pt}\isaconst{Suc}\ {\isadigit{0}}{\isacharparenright}{\kern0pt}\ \isafree{gU}{\isacharparenright}{\kern0pt}\ \isavar{b}{\isacharparenright}{\kern0pt}{\isacharparenright}{\kern0pt}\ {\isacharparenleft}{\kern0pt}\isaconst{bsub}\ \isavar{x}\ {\isacharparenleft}{\kern0pt}\isafree{cO}\ {\isacharparenleft}{\kern0pt}\isaconst{subf{\isacharunderscore}{\kern0pt}lift}\ {\isadigit{0}}\ {\isacharparenleft}{\kern0pt}\isaconst{Suc}\ {\isadigit{0}}{\isacharparenright}{\kern0pt}\ \isavar{{\isasymtau}}{\isacharparenright}{\kern0pt}\ {\isacharparenleft}{\kern0pt}\isaconst{lift}\ {\isadigit{0}}\ {\isacharparenleft}{\kern0pt}\isaconst{Suc}\ {\isadigit{0}}{\isacharparenright}{\kern0pt}\ \isafree{gU}{\isacharparenright}{\kern0pt}\ \isavar{b{\isacharprime}{\kern0pt}}{\isacharparenright}{\kern0pt}{\isacharparenright}{\kern0pt}}%
}%
\SNIP{Hybrids-Paper-Statements:thm:gml-fam-M-0}{%
\isakeywordONE{thm}\isamarkupfalse%
\ gml{\isacharunderscore}{\kern0pt}fam{\isacharunderscore}{\kern0pt}M%
\isanewline%
}%
\SNIP{Hybrids-Paper-Statements:thm:gml-fam-M-1}{%
\isa{{\isasymlbrakk}\isaconst{gml{\isacharunderscore}{\kern0pt}El}\ {\isacharparenleft}{\kern0pt}\isavar{A}\ {\isacharhash}{\kern0pt}\ \isavar{{\isasymGamma}}{\isacharparenright}{\kern0pt}\ \isavar{b}\ \isavar{B}{\isacharsemicolon}{\kern0pt}\ \isaconst{gml{\isacharunderscore}{\kern0pt}ok}\ \isavar{{\isasymDelta}}\ \isavar{{\isasymtau}}\ \isavar{{\isasymGamma}}{\isacharsemicolon}{\kern0pt}\ \isaconst{wfcW}\ \isafree{W}\ \isavar{{\isasymDelta}{\isacharprime}{\kern0pt}}{\isacharsemicolon}{\kern0pt}\ {\isasymAnd}\isabound{{\isasymphi}}{\isachardot}{\kern0pt}\ \isavar{{\isasymDelta}}\ {\isasymturnstile}\ \isabound{{\isasymphi}}\ {\isasymLongrightarrow}\ \isavar{{\isasymDelta}{\isacharprime}{\kern0pt}}\ {\isasymturnstile}\ \isabound{{\isasymphi}}{\isacharsemicolon}{\kern0pt}\ \isavar{{\isasymDelta}{\isacharprime}{\kern0pt}}\ {\isasymturnstile}\ \isafree{sS}\ \isavar{x}{\isacharsemicolon}{\kern0pt}\ \isavar{{\isasymDelta}{\isacharprime}{\kern0pt}}\ {\isasymturnstile}\ \isafree{sMem}\ \isavar{x}\ {\isacharparenleft}{\kern0pt}\isafree{cT}\ \isavar{{\isasymtau}}\ \isafree{gU}\ \isavar{A}{\isacharparenright}{\kern0pt}{\isasymrbrakk}\ {\isasymLongrightarrow}\ \isavar{{\isasymDelta}{\isacharprime}{\kern0pt}}\ {\isasymturnstile}\ \isafree{sMem}\ {\isacharparenleft}{\kern0pt}\isaconst{bsub}\ \isavar{x}\ {\isacharparenleft}{\kern0pt}\isafree{cO}\ {\isacharparenleft}{\kern0pt}\isaconst{subf{\isacharunderscore}{\kern0pt}lift}\ {\isadigit{0}}\ {\isacharparenleft}{\kern0pt}\isaconst{Suc}\ {\isadigit{0}}{\isacharparenright}{\kern0pt}\ \isavar{{\isasymtau}}{\isacharparenright}{\kern0pt}\ {\isacharparenleft}{\kern0pt}\isaconst{lift}\ {\isadigit{0}}\ {\isacharparenleft}{\kern0pt}\isaconst{Suc}\ {\isadigit{0}}{\isacharparenright}{\kern0pt}\ \isafree{gU}{\isacharparenright}{\kern0pt}\ \isavar{b}{\isacharparenright}{\kern0pt}{\isacharparenright}{\kern0pt}\ {\isacharparenleft}{\kern0pt}\isaconst{bsub}\ \isavar{x}\ {\isacharparenleft}{\kern0pt}\isafree{cT}\ {\isacharparenleft}{\kern0pt}\isaconst{subf{\isacharunderscore}{\kern0pt}lift}\ {\isadigit{0}}\ {\isacharparenleft}{\kern0pt}\isaconst{Suc}\ {\isadigit{0}}{\isacharparenright}{\kern0pt}\ \isavar{{\isasymtau}}{\isacharparenright}{\kern0pt}\ {\isacharparenleft}{\kern0pt}\isaconst{lift}\ {\isadigit{0}}\ {\isacharparenleft}{\kern0pt}\isaconst{Suc}\ {\isadigit{0}}{\isacharparenright}{\kern0pt}\ \isafree{gU}{\isacharparenright}{\kern0pt}\ \isavar{B}{\isacharparenright}{\kern0pt}{\isacharparenright}{\kern0pt}}%
}%
\SNIP{Hybrids-Paper-Statements:thm:gml-fam-S-0}{%
\isakeywordONE{thm}\isamarkupfalse%
\ gml{\isacharunderscore}{\kern0pt}fam{\isacharunderscore}{\kern0pt}S%
\isanewline%
}%
\SNIP{Hybrids-Paper-Statements:thm:gml-fam-S-1}{%
\isa{{\isasymlbrakk}\isaconst{gml{\isacharunderscore}{\kern0pt}Ty}\ {\isacharparenleft}{\kern0pt}\isavar{A}\ {\isacharhash}{\kern0pt}\ \isavar{{\isasymGamma}}{\isacharparenright}{\kern0pt}\ \isavar{B}{\isacharsemicolon}{\kern0pt}\ \isaconst{gml{\isacharunderscore}{\kern0pt}ok}\ \isavar{{\isasymDelta}}\ \isavar{{\isasymtau}}\ \isavar{{\isasymGamma}}{\isacharsemicolon}{\kern0pt}\ \isaconst{wfcW}\ \isafree{W}\ \isavar{{\isasymDelta}{\isacharprime}{\kern0pt}}{\isacharsemicolon}{\kern0pt}\ {\isasymAnd}\isabound{{\isasymphi}}{\isachardot}{\kern0pt}\ \isavar{{\isasymDelta}}\ {\isasymturnstile}\ \isabound{{\isasymphi}}\ {\isasymLongrightarrow}\ \isavar{{\isasymDelta}{\isacharprime}{\kern0pt}}\ {\isasymturnstile}\ \isabound{{\isasymphi}}{\isacharsemicolon}{\kern0pt}\ \isavar{{\isasymDelta}{\isacharprime}{\kern0pt}}\ {\isasymturnstile}\ \isafree{sS}\ \isavar{x}{\isacharsemicolon}{\kern0pt}\ \isavar{{\isasymDelta}{\isacharprime}{\kern0pt}}\ {\isasymturnstile}\ \isafree{sMem}\ \isavar{x}\ {\isacharparenleft}{\kern0pt}\isafree{cT}\ \isavar{{\isasymtau}}\ \isafree{gU}\ \isavar{A}{\isacharparenright}{\kern0pt}{\isasymrbrakk}\ {\isasymLongrightarrow}\ \isavar{{\isasymDelta}{\isacharprime}{\kern0pt}}\ {\isasymturnstile}\ \isafree{sS}\ {\isacharparenleft}{\kern0pt}\isaconst{bsub}\ \isavar{x}\ {\isacharparenleft}{\kern0pt}\isafree{cT}\ {\isacharparenleft}{\kern0pt}\isaconst{subf{\isacharunderscore}{\kern0pt}lift}\ {\isadigit{0}}\ {\isacharparenleft}{\kern0pt}\isaconst{Suc}\ {\isadigit{0}}{\isacharparenright}{\kern0pt}\ \isavar{{\isasymtau}}{\isacharparenright}{\kern0pt}\ {\isacharparenleft}{\kern0pt}\isaconst{lift}\ {\isadigit{0}}\ {\isacharparenleft}{\kern0pt}\isaconst{Suc}\ {\isadigit{0}}{\isacharparenright}{\kern0pt}\ \isafree{gU}{\isacharparenright}{\kern0pt}\ \isavar{B}{\isacharparenright}{\kern0pt}{\isacharparenright}{\kern0pt}}%
}%
\SNIP{Hybrids-Paper-Statements:thm:gml-inst-eq-0}{%
\isakeywordONE{thm}\isamarkupfalse%
\ gml{\isacharunderscore}{\kern0pt}inst{\isacharunderscore}{\kern0pt}eq%
\isanewline%
}%
\SNIP{Hybrids-Paper-Statements:thm:gml-inst-eq-1}{%
\isa{\isafree{cT}\ \isavar{{\isasymtau}}\ \isafree{gU}\ {\isacharparenleft}{\kern0pt}\isafree{jiT}\ \isavar{a}\ \isavar{B}{\isacharparenright}{\kern0pt}\ {\isacharequal}{\kern0pt}\ \isaconst{bsub}\ {\isacharparenleft}{\kern0pt}\isafree{cO}\ \isavar{{\isasymtau}}\ \isafree{gU}\ \isavar{a}{\isacharparenright}{\kern0pt}\ {\isacharparenleft}{\kern0pt}\isafree{cT}\ {\isacharparenleft}{\kern0pt}\isaconst{subf{\isacharunderscore}{\kern0pt}lift}\ {\isadigit{0}}\ {\isacharparenleft}{\kern0pt}\isaconst{Suc}\ {\isadigit{0}}{\isacharparenright}{\kern0pt}\ \isavar{{\isasymtau}}{\isacharparenright}{\kern0pt}\ {\isacharparenleft}{\kern0pt}\isaconst{lift}\ {\isadigit{0}}\ {\isacharparenleft}{\kern0pt}\isaconst{Suc}\ {\isadigit{0}}{\isacharparenright}{\kern0pt}\ \isafree{gU}{\isacharparenright}{\kern0pt}\ \isavar{B}{\isacharparenright}{\kern0pt}\isasep\isanewline%
}%
\SNIP{Hybrids-Paper-Statements:thm:gml-inst-eq-2}{%
\isafree{cO}\ \isavar{{\isasymtau}}\ \isafree{gU}\ {\isacharparenleft}{\kern0pt}\isafree{jiO}\ \isavar{a}\ \isavar{b}{\isacharparenright}{\kern0pt}\ {\isacharequal}{\kern0pt}\ \isaconst{bsub}\ {\isacharparenleft}{\kern0pt}\isafree{cO}\ \isavar{{\isasymtau}}\ \isafree{gU}\ \isavar{a}{\isacharparenright}{\kern0pt}\ {\isacharparenleft}{\kern0pt}\isafree{cO}\ {\isacharparenleft}{\kern0pt}\isaconst{subf{\isacharunderscore}{\kern0pt}lift}\ {\isadigit{0}}\ {\isacharparenleft}{\kern0pt}\isaconst{Suc}\ {\isadigit{0}}{\isacharparenright}{\kern0pt}\ \isavar{{\isasymtau}}{\isacharparenright}{\kern0pt}\ {\isacharparenleft}{\kern0pt}\isaconst{lift}\ {\isadigit{0}}\ {\isacharparenleft}{\kern0pt}\isaconst{Suc}\ {\isadigit{0}}{\isacharparenright}{\kern0pt}\ \isafree{gU}{\isacharparenright}{\kern0pt}\ \isavar{b}{\isacharparenright}{\kern0pt}}%
}%
\SNIP{Hybrids-Paper-Statements:thm:gml-inst-eq'-0}{%
\isakeywordONE{thm}\isamarkupfalse%
\ gml{\isacharunderscore}{\kern0pt}inst{\isacharunderscore}{\kern0pt}eq{\isacharprime}{\kern0pt}%
\isanewline%
}%
\SNIP{Hybrids-Paper-Statements:thm:gml-inst-eq'-1}{%
\isa{\isafree{cT}\ \isavar{{\isasymtau}}\ \isafree{gU}\ {\isacharparenleft}{\kern0pt}\isafree{jiT}\ \isavar{a}\ \isavar{B}{\isacharparenright}{\kern0pt}\ {\isacharequal}{\kern0pt}\ \isafree{cT}\ {\isacharparenleft}{\kern0pt}\isaconst{case{\isacharunderscore}{\kern0pt}nat}\ {\isacharparenleft}{\kern0pt}\isafree{cO}\ \isavar{{\isasymtau}}\ \isafree{gU}\ \isavar{a}{\isacharparenright}{\kern0pt}\ \isavar{{\isasymtau}}{\isacharparenright}{\kern0pt}\ \isafree{gU}\ \isavar{B}\isasep\isanewline%
}%
\SNIP{Hybrids-Paper-Statements:thm:gml-inst-eq'-2}{%
\isafree{cO}\ \isavar{{\isasymtau}}\ \isafree{gU}\ {\isacharparenleft}{\kern0pt}\isafree{jiO}\ \isavar{a}\ \isavar{b}{\isacharparenright}{\kern0pt}\ {\isacharequal}{\kern0pt}\ \isafree{cO}\ {\isacharparenleft}{\kern0pt}\isaconst{case{\isacharunderscore}{\kern0pt}nat}\ {\isacharparenleft}{\kern0pt}\isafree{cO}\ \isavar{{\isasymtau}}\ \isafree{gU}\ \isavar{a}{\isacharparenright}{\kern0pt}\ \isavar{{\isasymtau}}{\isacharparenright}{\kern0pt}\ \isafree{gU}\ \isavar{b}}%
}%
\SNIP{Hybrids-Paper-Statements:thm:gml-ok-Wsl-0}{%
\isakeywordONE{thm}\isamarkupfalse%
\ gml{\isacharunderscore}{\kern0pt}ok{\isacharunderscore}{\kern0pt}Wsl%
\isanewline%
}%
\SNIP{Hybrids-Paper-Statements:thm:gml-ok-Wsl-1}{%
\isa{\isaconst{gml{\isacharunderscore}{\kern0pt}ok}\ \isavar{{\isasymDelta}}\ \isavar{{\isasymtau}}\ \isavar{{\isasymGamma}}\ {\isasymLongrightarrow}\ \isafree{W}\ {\isacharparenleft}{\kern0pt}\isafree{cT}\ {\isacharparenleft}{\kern0pt}\isaconst{subf{\isacharunderscore}{\kern0pt}lift}\ {\isadigit{0}}\ {\isacharparenleft}{\kern0pt}\isaconst{Suc}\ {\isadigit{0}}{\isacharparenright}{\kern0pt}\ \isavar{{\isasymtau}}{\isacharparenright}{\kern0pt}\ {\isacharparenleft}{\kern0pt}\isaconst{lift}\ {\isadigit{0}}\ {\isacharparenleft}{\kern0pt}\isaconst{Suc}\ {\isadigit{0}}{\isacharparenright}{\kern0pt}\ \isafree{gU}{\isacharparenright}{\kern0pt}\ \isavar{A}{\isacharparenright}{\kern0pt}\isasep\isanewline%
}%
\SNIP{Hybrids-Paper-Statements:thm:gml-ok-Wsl-2}{%
\isaconst{gml{\isacharunderscore}{\kern0pt}ok}\ \isavar{{\isasymDelta}}\ \isavar{{\isasymtau}}\ \isavar{{\isasymGamma}}\ {\isasymLongrightarrow}\ \isafree{W}\ {\isacharparenleft}{\kern0pt}\isafree{cO}\ {\isacharparenleft}{\kern0pt}\isaconst{subf{\isacharunderscore}{\kern0pt}lift}\ {\isadigit{0}}\ {\isacharparenleft}{\kern0pt}\isaconst{Suc}\ {\isadigit{0}}{\isacharparenright}{\kern0pt}\ \isavar{{\isasymtau}}{\isacharparenright}{\kern0pt}\ {\isacharparenleft}{\kern0pt}\isaconst{lift}\ {\isadigit{0}}\ {\isacharparenleft}{\kern0pt}\isaconst{Suc}\ {\isadigit{0}}{\isacharparenright}{\kern0pt}\ \isafree{gU}{\isacharparenright}{\kern0pt}\ \isavar{a}{\isacharparenright}{\kern0pt}}%
}%
\SNIP{Hybrids-Paper-Statements:thm:gml-ok-ext-0}{%
\isakeywordONE{thm}\isamarkupfalse%
\ gml{\isacharunderscore}{\kern0pt}ok{\isacharunderscore}{\kern0pt}ext%
\isanewline%
}%
\SNIP{Hybrids-Paper-Statements:thm:gml-ok-ext-1}{%
\isa{{\isasymlbrakk}\isaconst{gml{\isacharunderscore}{\kern0pt}ok}\ \isavar{{\isasymDelta}}\ \isavar{{\isasymtau}}\ \isavar{{\isasymGamma}}{\isacharsemicolon}{\kern0pt}\ \isaconst{wfcW}\ \isafree{W}\ \isavar{{\isasymDelta}{\isacharprime}{\kern0pt}}{\isacharsemicolon}{\kern0pt}\ {\isasymAnd}\isabound{{\isasymphi}}{\isachardot}{\kern0pt}\ \isavar{{\isasymDelta}}\ {\isasymturnstile}\ \isabound{{\isasymphi}}\ {\isasymLongrightarrow}\ \isavar{{\isasymDelta}{\isacharprime}{\kern0pt}}\ {\isasymturnstile}\ \isabound{{\isasymphi}}{\isacharsemicolon}{\kern0pt}\ \isavar{{\isasymDelta}{\isacharprime}{\kern0pt}}\ {\isasymturnstile}\ \isafree{sS}\ \isavar{x}{\isacharsemicolon}{\kern0pt}\ \isavar{{\isasymDelta}{\isacharprime}{\kern0pt}}\ {\isasymturnstile}\ \isafree{sMem}\ \isavar{x}\ {\isacharparenleft}{\kern0pt}\isafree{cT}\ \isavar{{\isasymtau}}\ \isafree{gU}\ \isavar{A}{\isacharparenright}{\kern0pt}{\isasymrbrakk}\ {\isasymLongrightarrow}\ \isaconst{gml{\isacharunderscore}{\kern0pt}ok}\ \isavar{{\isasymDelta}{\isacharprime}{\kern0pt}}\ {\isacharparenleft}{\kern0pt}\isaconst{case{\isacharunderscore}{\kern0pt}nat}\ \isavar{x}\ \isavar{{\isasymtau}}{\isacharparenright}{\kern0pt}\ {\isacharparenleft}{\kern0pt}\isavar{A}\ {\isacharhash}{\kern0pt}\ \isavar{{\isasymGamma}}{\isacharparenright}{\kern0pt}}%
}%
\SNIP{Hybrids-Paper-Statements:thm:gml-ok-hd-0}{%
\isakeywordONE{thm}\isamarkupfalse%
\ gml{\isacharunderscore}{\kern0pt}ok{\isacharunderscore}{\kern0pt}hd%
\isanewline%
}%
\SNIP{Hybrids-Paper-Statements:thm:gml-ok-hd-1}{%
\isa{\isaconst{gml{\isacharunderscore}{\kern0pt}ok}\ \isavar{{\isasymDelta}}\ \isavar{{\isasymtau}}\ {\isacharparenleft}{\kern0pt}\isavar{A}\ {\isacharhash}{\kern0pt}\ \isavar{{\isasymGamma}}{\isacharparenright}{\kern0pt}\ {\isasymLongrightarrow}\ \isavar{{\isasymDelta}}\ {\isasymturnstile}\ \isafree{sS}\ {\isacharparenleft}{\kern0pt}\isavar{{\isasymtau}}\ {\isadigit{0}}{\isacharparenright}{\kern0pt}\isasep\isanewline%
}%
\SNIP{Hybrids-Paper-Statements:thm:gml-ok-hd-2}{%
\isaconst{gml{\isacharunderscore}{\kern0pt}ok}\ \isavar{{\isasymDelta}}\ \isavar{{\isasymtau}}\ {\isacharparenleft}{\kern0pt}\isavar{A}\ {\isacharhash}{\kern0pt}\ \isavar{{\isasymGamma}}{\isacharparenright}{\kern0pt}\ {\isasymLongrightarrow}\ \isavar{{\isasymDelta}}\ {\isasymturnstile}\ \isafree{sMem}\ {\isacharparenleft}{\kern0pt}\isavar{{\isasymtau}}\ {\isadigit{0}}{\isacharparenright}{\kern0pt}\ {\isacharparenleft}{\kern0pt}\isafree{cT}\ {\isacharparenleft}{\kern0pt}{\isasymlambda}\isabound{i}{\isachardot}{\kern0pt}\ \isavar{{\isasymtau}}\ {\isacharparenleft}{\kern0pt}\isaconst{Suc}\ \isabound{i}{\isacharparenright}{\kern0pt}{\isacharparenright}{\kern0pt}\ \isafree{gU}\ \isavar{A}{\isacharparenright}{\kern0pt}}%
}%
\SNIP{Hybrids-Paper-Statements:thm:gml-ok-inst-0}{%
\isakeywordONE{thm}\isamarkupfalse%
\ gml{\isacharunderscore}{\kern0pt}ok{\isacharunderscore}{\kern0pt}inst%
\isanewline%
}%
\SNIP{Hybrids-Paper-Statements:thm:gml-ok-inst-1}{%
\isa{{\isasymlbrakk}\isaconst{gml{\isacharunderscore}{\kern0pt}El}\ \isavar{{\isasymGamma}}\ \isavar{a}\ \isavar{A}{\isacharsemicolon}{\kern0pt}\ \isaconst{gml{\isacharunderscore}{\kern0pt}ok}\ \isavar{{\isasymDelta}}\ \isavar{{\isasymtau}}\ \isavar{{\isasymGamma}}{\isasymrbrakk}\ {\isasymLongrightarrow}\ \isaconst{gml{\isacharunderscore}{\kern0pt}ok}\ \isavar{{\isasymDelta}}\ {\isacharparenleft}{\kern0pt}\isaconst{case{\isacharunderscore}{\kern0pt}nat}\ {\isacharparenleft}{\kern0pt}\isafree{cO}\ \isavar{{\isasymtau}}\ \isafree{gU}\ \isavar{a}{\isacharparenright}{\kern0pt}\ \isavar{{\isasymtau}}{\isacharparenright}{\kern0pt}\ {\isacharparenleft}{\kern0pt}\isavar{A}\ {\isacharhash}{\kern0pt}\ \isavar{{\isasymGamma}}{\isacharparenright}{\kern0pt}}%
}%
\SNIP{Hybrids-Paper-Statements:thm:gml-ok-tl-0}{%
\isakeywordONE{thm}\isamarkupfalse%
\ gml{\isacharunderscore}{\kern0pt}ok{\isacharunderscore}{\kern0pt}tl%
\isanewline%
}%
\SNIP{Hybrids-Paper-Statements:thm:gml-ok-tl-1}{%
\isa{\isaconst{gml{\isacharunderscore}{\kern0pt}ok}\ \isavar{{\isasymDelta}}\ \isavar{{\isasymtau}}\ {\isacharparenleft}{\kern0pt}\isavar{A}\ {\isacharhash}{\kern0pt}\ \isavar{{\isasymGamma}}{\isacharparenright}{\kern0pt}\ {\isasymLongrightarrow}\ \isaconst{gml{\isacharunderscore}{\kern0pt}ok}\ \isavar{{\isasymDelta}}\ {\isacharparenleft}{\kern0pt}{\isasymlambda}\isabound{i}{\isachardot}{\kern0pt}\ \isavar{{\isasymtau}}\ {\isacharparenleft}{\kern0pt}\isaconst{Suc}\ \isabound{i}{\isacharparenright}{\kern0pt}{\isacharparenright}{\kern0pt}\ \isavar{{\isasymGamma}}}%
}%
\SNIP{Hybrids-Paper-Statements:thm:gml-s-eqMorEl-0}{%
\isakeywordONE{thm}\isamarkupfalse%
\ gml{\isacharunderscore}{\kern0pt}s{\isacharunderscore}{\kern0pt}eqMorEl%
\isanewline%
}%
\SNIP{Hybrids-Paper-Statements:thm:gml-s-eqMorEl-1}{%
\isa{{\isasymlbrakk}\isaconst{gml{\isacharunderscore}{\kern0pt}El}\ \isavar{{\isasymGamma}}\ \isavar{b}\ \isavar{B}{\isacharsemicolon}{\kern0pt}\ \isavar{k}\ {\isasymle}\ \isaconst{length}\ \isavar{{\isasymGamma}}{\isacharsemicolon}{\kern0pt}\ \isaconst{gml{\isacharunderscore}{\kern0pt}Mor}\ \isavar{{\isasymDelta}}\ {\isacharparenleft}{\kern0pt}{\isasymlambda}\isabound{i}{\isachardot}{\kern0pt}\ \isavar{{\isasymsigma}}\ {\isacharparenleft}{\kern0pt}\isavar{k}\ {\isacharplus}{\kern0pt}\ \isabound{i}{\isacharparenright}{\kern0pt}{\isacharparenright}{\kern0pt}\ {\isacharparenleft}{\kern0pt}\isaconst{drop}\ \isavar{k}\ \isavar{{\isasymGamma}}{\isacharparenright}{\kern0pt}{\isacharsemicolon}{\kern0pt}\ {\isasymAnd}\isabound{i}{\isachardot}{\kern0pt}\ \isaconst{Suc}\ \isabound{i}\ {\isacharless}{\kern0pt}\ \isavar{k}\ {\isasymLongrightarrow}\ \isaconst{gml{\isacharunderscore}{\kern0pt}Ty}\ {\isacharparenleft}{\kern0pt}\isaconst{drop}\ {\isacharparenleft}{\kern0pt}\isaconst{Suc}\ \isabound{i}{\isacharparenright}{\kern0pt}\ \isavar{{\isasymGamma}}{\isacharparenright}{\kern0pt}\ {\isacharparenleft}{\kern0pt}\isavar{{\isasymGamma}}\ {\isacharbang}{\kern0pt}\ \isabound{i}{\isacharparenright}{\kern0pt}{\isacharsemicolon}{\kern0pt}\ {\isasymAnd}\isabound{i}{\isachardot}{\kern0pt}\ \isabound{i}\ {\isacharless}{\kern0pt}\ \isavar{k}\ {\isasymLongrightarrow}\ \isaconst{gml{\isacharunderscore}{\kern0pt}ElEq}\ \isavar{{\isasymDelta}}\ {\isacharparenleft}{\kern0pt}\isavar{{\isasymsigma}}\ \isabound{i}{\isacharparenright}{\kern0pt}\ {\isacharparenleft}{\kern0pt}\isavar{{\isasymsigma}{\isacharprime}{\kern0pt}}\ \isabound{i}{\isacharparenright}{\kern0pt}\ {\isacharparenleft}{\kern0pt}\isafree{jsT}\ {\isacharparenleft}{\kern0pt}{\isasymlambda}\isabound{j}{\isachardot}{\kern0pt}\ \isavar{{\isasymsigma}}\ {\isacharparenleft}{\kern0pt}\isaconst{Suc}\ {\isacharparenleft}{\kern0pt}\isabound{i}\ {\isacharplus}{\kern0pt}\ \isabound{j}{\isacharparenright}{\kern0pt}{\isacharparenright}{\kern0pt}{\isacharparenright}{\kern0pt}\ {\isacharparenleft}{\kern0pt}\isavar{{\isasymGamma}}\ {\isacharbang}{\kern0pt}\ \isabound{i}{\isacharparenright}{\kern0pt}{\isacharparenright}{\kern0pt}{\isacharsemicolon}{\kern0pt}\ {\isasymAnd}\isabound{i}{\isachardot}{\kern0pt}\ \isavar{k}\ {\isasymle}\ \isabound{i}\ {\isasymLongrightarrow}\ \isavar{{\isasymsigma}{\isacharprime}{\kern0pt}}\ \isabound{i}\ {\isacharequal}{\kern0pt}\ \isavar{{\isasymsigma}}\ \isabound{i}{\isasymrbrakk}\ {\isasymLongrightarrow}\ \isaconst{gml{\isacharunderscore}{\kern0pt}ElEq}\ \isavar{{\isasymDelta}}\ {\isacharparenleft}{\kern0pt}\isafree{jsO}\ \isavar{{\isasymsigma}}\ \isavar{b}{\isacharparenright}{\kern0pt}\ {\isacharparenleft}{\kern0pt}\isafree{jsO}\ \isavar{{\isasymsigma}{\isacharprime}{\kern0pt}}\ \isavar{b}{\isacharparenright}{\kern0pt}\ {\isacharparenleft}{\kern0pt}\isafree{jsT}\ \isavar{{\isasymsigma}}\ \isavar{B}{\isacharparenright}{\kern0pt}}%
}%
\SNIP{Hybrids-Paper-Statements:thm:gml-s-hyp-0}{%
\isakeywordONE{thm}\isamarkupfalse%
\ gml{\isacharunderscore}{\kern0pt}s{\isacharunderscore}{\kern0pt}hyp%
\isanewline%
}%
\SNIP{Hybrids-Paper-Statements:thm:gml-s-hyp-1}{%
\isa{\isaconst{gml{\isacharunderscore}{\kern0pt}Ty}\ \isavar{{\isasymGamma}}\ \isavar{A}\ {\isasymLongrightarrow}\ \isaconst{gml{\isacharunderscore}{\kern0pt}El}\ {\isacharparenleft}{\kern0pt}\isavar{A}\ {\isacharhash}{\kern0pt}\ \isavar{{\isasymGamma}}{\isacharparenright}{\kern0pt}\ {\isacharparenleft}{\kern0pt}\isafree{jV}\ {\isadigit{0}}{\isacharparenright}{\kern0pt}\ {\isacharparenleft}{\kern0pt}\isafree{jlT}\ \isavar{A}{\isacharparenright}{\kern0pt}}%
}%
\SNIP{Hybrids-Paper-Statements:context:gml-fall-0}{%
\isakeywordONE{context}\isamarkupfalse%
\ gml{\isacharunderscore}{\kern0pt}fall%
}%
\SNIP{Hybrids-Paper-Statements:thm:gml-interp-0}{%
\isakeywordONE{thm}\isamarkupfalse%
\ gml{\isacharunderscore}{\kern0pt}interp%
\isanewline%
}%
\SNIP{Hybrids-Paper-Statements:thm:gml-interp-1}{%
\isa{\isaconst{gml{\isacharunderscore}{\kern0pt}derF}\ \isavar{n}\ \isavar{J}\ {\isasymLongrightarrow}\ \isaconst{gmlRF{\isachardot}{\kern0pt}gml{\isacharunderscore}{\kern0pt}holds}\ \isavar{J}}%
}%
\SNIP{Hybrids-Paper-Statements:thm:gml-interp-ElEq-closed-0}{%
\isakeywordONE{thm}\isamarkupfalse%
\ gml{\isacharunderscore}{\kern0pt}interp{\isacharunderscore}{\kern0pt}ElEq{\isacharunderscore}{\kern0pt}closed%
\isanewline%
}%
\SNIP{Hybrids-Paper-Statements:thm:gml-interp-ElEq-closed-1}{%
\isa{{\isasymlbrakk}\isaconst{gml{\isacharunderscore}{\kern0pt}der}\ {\isacharparenleft}{\kern0pt}\isaconst{JElEq}\ {\isacharbrackleft}{\kern0pt}{\isacharbrackright}{\kern0pt}\ \isavar{a}\ \isavar{b}\ \isavar{A}{\isacharparenright}{\kern0pt}{\isacharsemicolon}{\kern0pt}\ \isaconst{wfcW}\ \isafree{W}\ \isavar{{\isasymDelta}}{\isacharsemicolon}{\kern0pt}\ {\isasymAnd}\isabound{{\isasymphi}}{\isachardot}{\kern0pt}\ \isafree{gBase}\ {\isasymturnstile}\ \isabound{{\isasymphi}}\ {\isasymLongrightarrow}\ \isavar{{\isasymDelta}}\ {\isasymturnstile}\ \isabound{{\isasymphi}}{\isasymrbrakk}\ {\isasymLongrightarrow}\ \isavar{{\isasymDelta}}\ {\isasymturnstile}\ \isafree{sEq}\ {\isacharparenleft}{\kern0pt}\isaconst{gml{\isacharunderscore}{\kern0pt}tO}\ \isavar{a}{\isacharparenright}{\kern0pt}\ {\isacharparenleft}{\kern0pt}\isaconst{gml{\isacharunderscore}{\kern0pt}tO}\ \isavar{b}{\isacharparenright}{\kern0pt}}%
}%
\SNIP{Hybrids-Paper-Statements:thm:gml-interp-El-closed-0}{%
\isakeywordONE{thm}\isamarkupfalse%
\ gml{\isacharunderscore}{\kern0pt}interp{\isacharunderscore}{\kern0pt}El{\isacharunderscore}{\kern0pt}closed%
\isanewline%
}%
\SNIP{Hybrids-Paper-Statements:thm:gml-interp-El-closed-1}{%
\isa{{\isasymlbrakk}\isaconst{gml{\isacharunderscore}{\kern0pt}der}\ {\isacharparenleft}{\kern0pt}\isaconst{JEl}\ {\isacharbrackleft}{\kern0pt}{\isacharbrackright}{\kern0pt}\ \isavar{a}\ \isavar{A}{\isacharparenright}{\kern0pt}{\isacharsemicolon}{\kern0pt}\ \isaconst{wfcW}\ \isafree{W}\ \isavar{{\isasymDelta}}{\isacharsemicolon}{\kern0pt}\ {\isasymAnd}\isabound{{\isasymphi}}{\isachardot}{\kern0pt}\ \isafree{gBase}\ {\isasymturnstile}\ \isabound{{\isasymphi}}\ {\isasymLongrightarrow}\ \isavar{{\isasymDelta}}\ {\isasymturnstile}\ \isabound{{\isasymphi}}{\isasymrbrakk}\ {\isasymLongrightarrow}\ \isavar{{\isasymDelta}}\ {\isasymturnstile}\ \isafree{sS}\ {\isacharparenleft}{\kern0pt}\isaconst{gml{\isacharunderscore}{\kern0pt}tT}\ \isavar{A}{\isacharparenright}{\kern0pt}\isasep\isanewline%
}%
\SNIP{Hybrids-Paper-Statements:thm:gml-interp-El-closed-2}{%
{\isasymlbrakk}\isaconst{gml{\isacharunderscore}{\kern0pt}der}\ {\isacharparenleft}{\kern0pt}\isaconst{JEl}\ {\isacharbrackleft}{\kern0pt}{\isacharbrackright}{\kern0pt}\ \isavar{a}\ \isavar{A}{\isacharparenright}{\kern0pt}{\isacharsemicolon}{\kern0pt}\ \isaconst{wfcW}\ \isafree{W}\ \isavar{{\isasymDelta}}{\isacharsemicolon}{\kern0pt}\ {\isasymAnd}\isabound{{\isasymphi}}{\isachardot}{\kern0pt}\ \isafree{gBase}\ {\isasymturnstile}\ \isabound{{\isasymphi}}\ {\isasymLongrightarrow}\ \isavar{{\isasymDelta}}\ {\isasymturnstile}\ \isabound{{\isasymphi}}{\isasymrbrakk}\ {\isasymLongrightarrow}\ \isavar{{\isasymDelta}}\ {\isasymturnstile}\ \isafree{sMem}\ {\isacharparenleft}{\kern0pt}\isaconst{gml{\isacharunderscore}{\kern0pt}tO}\ \isavar{a}{\isacharparenright}{\kern0pt}\ {\isacharparenleft}{\kern0pt}\isaconst{gml{\isacharunderscore}{\kern0pt}tT}\ \isavar{A}{\isacharparenright}{\kern0pt}}%
}%
\SNIP{Hybrids-Paper-Statements:context:gml-ffall-0}{%
\isakeywordONE{context}\isamarkupfalse%
\ gml{\isacharunderscore}{\kern0pt}ffall%
}%
\SNIP{Hybrids-Paper-Statements:thm:gml-interp-fin-0}{%
\isakeywordONE{thm}\isamarkupfalse%
\ gml{\isacharunderscore}{\kern0pt}interp{\isacharunderscore}{\kern0pt}fin%
\isanewline%
}%
\SNIP{Hybrids-Paper-Statements:thm:gml-interp-fin-1}{%
\isa{\isaconst{gml{\isacharunderscore}{\kern0pt}der{\isacharunderscore}{\kern0pt}fin}\ \isavar{J}\ {\isasymLongrightarrow}\ \isaconst{gmlRF{\isachardot}{\kern0pt}gml{\isacharunderscore}{\kern0pt}holds}\ \isavar{J}}%
}%
\SNIP{Hybrids-Paper-Statements:thm:gml-interp-fin-ElEq-closed-0}{%
\isakeywordONE{thm}\isamarkupfalse%
\ gml{\isacharunderscore}{\kern0pt}interp{\isacharunderscore}{\kern0pt}fin{\isacharunderscore}{\kern0pt}ElEq{\isacharunderscore}{\kern0pt}closed%
\isanewline%
}%
\SNIP{Hybrids-Paper-Statements:thm:gml-interp-fin-ElEq-closed-1}{%
\isa{{\isasymlbrakk}\isaconst{gml{\isacharunderscore}{\kern0pt}der{\isacharunderscore}{\kern0pt}fin}\ {\isacharparenleft}{\kern0pt}\isaconst{JElEq}\ {\isacharbrackleft}{\kern0pt}{\isacharbrackright}{\kern0pt}\ \isavar{a}\ \isavar{b}\ \isavar{A}{\isacharparenright}{\kern0pt}{\isacharsemicolon}{\kern0pt}\ \isaconst{wfcW}\ \isafree{W}\ \isavar{{\isasymDelta}}{\isacharsemicolon}{\kern0pt}\ {\isasymAnd}\isabound{{\isasymphi}}{\isachardot}{\kern0pt}\ \isafree{gBase}\ {\isasymturnstile}\ \isabound{{\isasymphi}}\ {\isasymLongrightarrow}\ \isavar{{\isasymDelta}}\ {\isasymturnstile}\ \isabound{{\isasymphi}}{\isasymrbrakk}\ {\isasymLongrightarrow}\ \isavar{{\isasymDelta}}\ {\isasymturnstile}\ \isafree{sEq}\ {\isacharparenleft}{\kern0pt}\isaconst{gml{\isacharunderscore}{\kern0pt}tO}\ \isavar{a}{\isacharparenright}{\kern0pt}\ {\isacharparenleft}{\kern0pt}\isaconst{gml{\isacharunderscore}{\kern0pt}tO}\ \isavar{b}{\isacharparenright}{\kern0pt}}%
}%
\SNIP{Hybrids-Paper-Statements:thm:gml-interp-fin-El-closed-0}{%
\isakeywordONE{thm}\isamarkupfalse%
\ gml{\isacharunderscore}{\kern0pt}interp{\isacharunderscore}{\kern0pt}fin{\isacharunderscore}{\kern0pt}El{\isacharunderscore}{\kern0pt}closed%
\isanewline%
}%
\SNIP{Hybrids-Paper-Statements:thm:gml-interp-fin-El-closed-1}{%
\isa{{\isasymlbrakk}\isaconst{gml{\isacharunderscore}{\kern0pt}der{\isacharunderscore}{\kern0pt}fin}\ {\isacharparenleft}{\kern0pt}\isaconst{JEl}\ {\isacharbrackleft}{\kern0pt}{\isacharbrackright}{\kern0pt}\ \isavar{a}\ \isavar{A}{\isacharparenright}{\kern0pt}{\isacharsemicolon}{\kern0pt}\ \isaconst{wfcW}\ \isafree{W}\ \isavar{{\isasymDelta}}{\isacharsemicolon}{\kern0pt}\ {\isasymAnd}\isabound{{\isasymphi}}{\isachardot}{\kern0pt}\ \isafree{gBase}\ {\isasymturnstile}\ \isabound{{\isasymphi}}\ {\isasymLongrightarrow}\ \isavar{{\isasymDelta}}\ {\isasymturnstile}\ \isabound{{\isasymphi}}{\isasymrbrakk}\ {\isasymLongrightarrow}\ \isavar{{\isasymDelta}}\ {\isasymturnstile}\ \isafree{sS}\ {\isacharparenleft}{\kern0pt}\isaconst{gml{\isacharunderscore}{\kern0pt}tT}\ \isavar{A}{\isacharparenright}{\kern0pt}\isasep\isanewline%
}%
\SNIP{Hybrids-Paper-Statements:thm:gml-interp-fin-El-closed-2}{%
{\isasymlbrakk}\isaconst{gml{\isacharunderscore}{\kern0pt}der{\isacharunderscore}{\kern0pt}fin}\ {\isacharparenleft}{\kern0pt}\isaconst{JEl}\ {\isacharbrackleft}{\kern0pt}{\isacharbrackright}{\kern0pt}\ \isavar{a}\ \isavar{A}{\isacharparenright}{\kern0pt}{\isacharsemicolon}{\kern0pt}\ \isaconst{wfcW}\ \isafree{W}\ \isavar{{\isasymDelta}}{\isacharsemicolon}{\kern0pt}\ {\isasymAnd}\isabound{{\isasymphi}}{\isachardot}{\kern0pt}\ \isafree{gBase}\ {\isasymturnstile}\ \isabound{{\isasymphi}}\ {\isasymLongrightarrow}\ \isavar{{\isasymDelta}}\ {\isasymturnstile}\ \isabound{{\isasymphi}}{\isasymrbrakk}\ {\isasymLongrightarrow}\ \isavar{{\isasymDelta}}\ {\isasymturnstile}\ \isafree{sMem}\ {\isacharparenleft}{\kern0pt}\isaconst{gml{\isacharunderscore}{\kern0pt}tO}\ \isavar{a}{\isacharparenright}{\kern0pt}\ {\isacharparenleft}{\kern0pt}\isaconst{gml{\isacharunderscore}{\kern0pt}tT}\ \isavar{A}{\isacharparenright}{\kern0pt}}%
}%
\SNIP{Hybrids-Paper-Statements:thm:gml-ok-closed-0}{%
\isakeywordONE{thm}\isamarkupfalse%
\ gml{\isacharunderscore}{\kern0pt}ok{\isacharunderscore}{\kern0pt}closed%
\isanewline%
}%
\SNIP{Hybrids-Paper-Statements:thm:gml-ok-closed-1}{%
\isa{{\isasymlbrakk}\isaconst{wfcW}\ \isafree{W}\ \isavar{{\isasymDelta}}{\isacharsemicolon}{\kern0pt}\ {\isasymAnd}\isabound{{\isasymphi}}{\isachardot}{\kern0pt}\ \isafree{gBase}\ {\isasymturnstile}\ \isabound{{\isasymphi}}\ {\isasymLongrightarrow}\ \isavar{{\isasymDelta}}\ {\isasymturnstile}\ \isabound{{\isasymphi}}{\isasymrbrakk}\ {\isasymLongrightarrow}\ \isaconst{gml{\isacharunderscore}{\kern0pt}ok}\ \isavar{{\isasymDelta}}\ \isaconst{trmVar}\ {\isacharbrackleft}{\kern0pt}{\isacharbrackright}{\kern0pt}}%
}%
\SNIP{Hybrids-Paper-Statements:context:gsetW-0}{%
\isakeywordONE{context}\isamarkupfalse%
\ gsetW%
}%
\SNIP{Hybrids-Paper-Statements:thm:gml-leib-eq-0}{%
\isakeywordONE{thm}\isamarkupfalse%
\ gml{\isacharunderscore}{\kern0pt}leib{\isacharunderscore}{\kern0pt}eq%
\isanewline%
}%
\SNIP{Hybrids-Paper-Statements:thm:gml-leib-eq-1}{%
\isa{{\isasymlbrakk}\isavar{{\isasymDelta}}\ {\isasymturnstile}\ \isafree{sEq}\ \isavar{x}\ \isavar{x{\isacharprime}{\kern0pt}}{\isacharsemicolon}{\kern0pt}\ \isavar{{\isasymDelta}}\ {\isasymturnstile}\ \isafree{sS}\ {\isacharparenleft}{\kern0pt}\isaconst{bsub}\ \isavar{x}\ \isavar{t}{\isacharparenright}{\kern0pt}{\isacharsemicolon}{\kern0pt}\ \isafree{W}\ \isavar{t}{\isasymrbrakk}\ {\isasymLongrightarrow}\ \isavar{{\isasymDelta}}\ {\isasymturnstile}\ \isafree{sEq}\ {\isacharparenleft}{\kern0pt}\isaconst{bsub}\ \isavar{x}\ \isavar{t}{\isacharparenright}{\kern0pt}\ {\isacharparenleft}{\kern0pt}\isaconst{bsub}\ \isavar{x{\isacharprime}{\kern0pt}}\ \isavar{t}{\isacharparenright}{\kern0pt}}%
}%
\SNIP{Hybrids-Paper-Statements:thm:gml-leib-mem-0}{%
\isakeywordONE{thm}\isamarkupfalse%
\ gml{\isacharunderscore}{\kern0pt}leib{\isacharunderscore}{\kern0pt}mem%
\isanewline%
}%
\SNIP{Hybrids-Paper-Statements:thm:gml-leib-mem-1}{%
\isa{{\isasymlbrakk}\isavar{{\isasymDelta}}\ {\isasymturnstile}\ \isafree{sEq}\ \isavar{x}\ \isavar{x{\isacharprime}{\kern0pt}}{\isacharsemicolon}{\kern0pt}\ \isavar{{\isasymDelta}}\ {\isasymturnstile}\ \isafree{sMem}\ \isavar{y}\ {\isacharparenleft}{\kern0pt}\isaconst{bsub}\ \isavar{x}\ \isavar{t}{\isacharparenright}{\kern0pt}{\isacharsemicolon}{\kern0pt}\ \isafree{W}\ \isavar{t}{\isasymrbrakk}\ {\isasymLongrightarrow}\ \isavar{{\isasymDelta}}\ {\isasymturnstile}\ \isafree{sMem}\ \isavar{y}\ {\isacharparenleft}{\kern0pt}\isaconst{bsub}\ \isavar{x{\isacharprime}{\kern0pt}}\ \isavar{t}{\isacharparenright}{\kern0pt}}%
}%
\SNIP{Hybrids-Paper-Statements:thm:gx0-XD-triv-0}{%
\isakeywordONE{thm}\isamarkupfalse%
\ gx{\isadigit{0}}{\isacharunderscore}{\kern0pt}XD{\isacharunderscore}{\kern0pt}triv%
\isanewline%
}%
\SNIP{Hybrids-Paper-Statements:thm:gx0-XD-triv-1}{%
\isa{\isaconst{gx{\isadigit{0}}{\isachardot}{\kern0pt}gx{\isacharunderscore}{\kern0pt}XD}\ \isavar{{\isasymGamma}\isactrlsub {\isadigit{0}}}}%
}%
\SNIP{Hybrids-Paper-Statements:thm:gz-J-gx0-0}{%
\isakeywordONE{thm}\isamarkupfalse%
\ gz{\isacharunderscore}{\kern0pt}J{\isacharunderscore}{\kern0pt}gx{\isadigit{0}}%
\isanewline%
}%
\SNIP{Hybrids-Paper-Statements:thm:gz-J-gx0-1}{%
\isa{\isaconst{gx{\isadigit{0}}{\isachardot}{\kern0pt}gx{\isacharunderscore}{\kern0pt}J}\ {\isacharequal}{\kern0pt}\ \isaconst{gz{\isacharunderscore}{\kern0pt}J}}%
}%
\SNIP{Hybrids-Paper-Statements:thm:gs-allE-beta-0}{%
\isakeywordONE{thm}\isamarkupfalse%
\ gs{\isacharunderscore}{\kern0pt}allE{\isacharunderscore}{\kern0pt}beta%
\isanewline%
}%
\SNIP{Hybrids-Paper-Statements:thm:gs-allE-beta-1}{%
\isa{{\isasymlbrakk}\isavar{{\isasymGamma}}\ {\isasymturnstile}\ \isafree{sAll}\ {\isacharparenleft}{\kern0pt}\isactrlbold {\isasymlambda}\isavar{b}{\isacharparenright}{\kern0pt}{\isacharsemicolon}{\kern0pt}\ \isavar{{\isasymGamma}}\ {\isasymturnstile}\ \isafree{sS}\ \isavar{x}{\isasymrbrakk}\ {\isasymLongrightarrow}\ \isavar{{\isasymGamma}}\ {\isasymturnstile}\ \isaconst{bsub}\ \isavar{x}\ \isavar{b}}%
}%
\SNIP{Hybrids-Paper-Statements:thm:gs-allI-fr-0}{%
\isakeywordONE{thm}\isamarkupfalse%
\ gs{\isacharunderscore}{\kern0pt}allI{\isacharunderscore}{\kern0pt}fr%
\isanewline%
}%
\SNIP{Hybrids-Paper-Statements:thm:gs-allI-fr-1}{%
\isa{{\isasymlbrakk}\isaconst{wfcW}\ \isafree{W}\ \isavar{{\isasymGamma}}{\isacharsemicolon}{\kern0pt}\ {\isasymnot}\ \isaconst{free}\ \isavar{i}\ \isavar{{\isasymGamma}}{\isacharsemicolon}{\kern0pt}\ {\isasymnot}\ \isaconst{free}\ \isavar{i}\ {\isacharparenleft}{\kern0pt}\isactrlbold {\isasymlambda}\isavar{b}{\isacharparenright}{\kern0pt}{\isacharsemicolon}{\kern0pt}\ \isafree{sS}\ {\isacharparenleft}{\kern0pt}\isaconst{trmVar}\ \isavar{i}{\isacharparenright}{\kern0pt}\ {\isasymtriangleright}\ \isavar{{\isasymGamma}}\ {\isasymturnstile}\ \isaconst{bsub}\ {\isacharparenleft}{\kern0pt}\isaconst{trmVar}\ \isavar{i}{\isacharparenright}{\kern0pt}\ \isavar{b}{\isasymrbrakk}\ {\isasymLongrightarrow}\ \isavar{{\isasymGamma}}\ {\isasymturnstile}\ \isafree{sAll}\ {\isacharparenleft}{\kern0pt}\isactrlbold {\isasymlambda}\isavar{b}{\isacharparenright}{\kern0pt}}%
}%
\SNIP{Hybrids-Paper-Statements:thm:gs-allI-open-0}{%
\isakeywordONE{thm}\isamarkupfalse%
\ gs{\isacharunderscore}{\kern0pt}allI{\isacharunderscore}{\kern0pt}open%
\isanewline%
}%
\SNIP{Hybrids-Paper-Statements:thm:gs-allI-open-1}{%
\isa{\isafree{sS}\ \isactrlbold v\isactrlsub {\isadigit{0}}\ {\isasymtriangleright}\ {\isasymupharpoonleft}\isavar{{\isasymGamma}}\ {\isasymturnstile}\ \isavar{c}\ {\isasymLongrightarrow}\ \isavar{{\isasymGamma}}\ {\isasymturnstile}\ \isafree{sAll}\ {\isacharparenleft}{\kern0pt}\isactrlbold {\isasymlambda}\isavar{c}{\isacharparenright}{\kern0pt}}%
}%
\SNIP{Hybrids-Paper-Statements:thm:gs-andI-0}{%
\isakeywordONE{thm}\isamarkupfalse%
\ gs{\isacharunderscore}{\kern0pt}andI%
\isanewline%
}%
\SNIP{Hybrids-Paper-Statements:thm:gs-andI-1}{%
\isa{{\isasymlbrakk}\isavar{{\isasymGamma}}\ {\isasymturnstile}\ \isavar{a}{\isacharsemicolon}{\kern0pt}\ \isavar{{\isasymGamma}}\ {\isasymturnstile}\ \isavar{b}{\isasymrbrakk}\ {\isasymLongrightarrow}\ \isavar{{\isasymGamma}}\ {\isasymturnstile}\ \isavar{a}\ \isactrlbold {\isasymand}\ \isavar{b}}%
}%
\SNIP{Hybrids-Paper-Statements:thm:gs-and-TB-0}{%
\isakeywordONE{thm}\isamarkupfalse%
\ gs{\isacharunderscore}{\kern0pt}and{\isacharunderscore}{\kern0pt}TB%
\isanewline%
}%
\SNIP{Hybrids-Paper-Statements:thm:gs-and-TB-1}{%
\isa{{\isasymlbrakk}\isavar{{\isasymGamma}}\ {\isasymturnstile}\ \isavar{p}\ \isactrlbold B{\isacharsemicolon}{\kern0pt}\ \isavar{p}\ {\isasymtriangleright}\ \isavar{{\isasymGamma}}\ {\isasymturnstile}\ \isavar{q}\ \isactrlbold B{\isasymrbrakk}\ {\isasymLongrightarrow}\ \isavar{{\isasymGamma}}\ {\isasymturnstile}\ \isavar{p}\ \isactrlbold {\isasymand}\ \isavar{q}\ \isactrlbold B}%
}%
\SNIP{Hybrids-Paper-Statements:thm:gs-ballI-0}{%
\isakeywordONE{thm}\isamarkupfalse%
\ gs{\isacharunderscore}{\kern0pt}ballI%
\isanewline%
}%
\SNIP{Hybrids-Paper-Statements:thm:gs-ballI-1}{%
\isa{{\isasymlbrakk}\isaconst{wfcW}\ \isafree{W}\ \isavar{{\isasymGamma}}{\isacharsemicolon}{\kern0pt}\ \isavar{{\isasymGamma}}\ {\isasymturnstile}\ \isafree{sS}\ \isavar{a}{\isacharsemicolon}{\kern0pt}\ \isafree{W}\ \isavar{g}{\isacharsemicolon}{\kern0pt}\ {\isasymAnd}\isabound{{\isasymDelta}}\ \isabound{x}{\isachardot}{\kern0pt}\ {\isasymlbrakk}\isaconst{wfcW}\ \isafree{W}\ \isabound{{\isasymDelta}}{\isacharsemicolon}{\kern0pt}\ {\isasymAnd}\isabound{{\isasymphi}}{\isachardot}{\kern0pt}\ \isavar{{\isasymGamma}}\ {\isasymturnstile}\ \isabound{{\isasymphi}}\ {\isasymLongrightarrow}\ \isabound{{\isasymDelta}}\ {\isasymturnstile}\ \isabound{{\isasymphi}}{\isacharsemicolon}{\kern0pt}\ \isabound{{\isasymDelta}}\ {\isasymturnstile}\ \isafree{sS}\ \isabound{x}{\isacharsemicolon}{\kern0pt}\ \isabound{{\isasymDelta}}\ {\isasymturnstile}\ \isafree{sMem}\ \isabound{x}\ \isavar{a}{\isasymrbrakk}\ {\isasymLongrightarrow}\ \isabound{{\isasymDelta}}\ {\isasymturnstile}\ \isavar{g}\ \isactrlbold {\isasymcdot}\ \isabound{x}{\isasymrbrakk}\ {\isasymLongrightarrow}\ \isavar{{\isasymGamma}}\ {\isasymturnstile}\ \isaconst{sBall}\ \isavar{a}\ \isavar{g}}%
}%
\SNIP{Hybrids-Paper-Statements:thm:gs-contrapos-0}{%
\isakeywordONE{thm}\isamarkupfalse%
\ gs{\isacharunderscore}{\kern0pt}contrapos%
\isanewline%
}%
\SNIP{Hybrids-Paper-Statements:thm:gs-contrapos-1}{%
\isa{{\isasymlbrakk}\isavar{{\isasymGamma}}\ {\isasymturnstile}\ \isavar{p}\ \isactrlbold B{\isacharsemicolon}{\kern0pt}\ \isavar{p}\ {\isasymtriangleright}\ \isavar{{\isasymGamma}}\ {\isasymturnstile}\ \isavar{q}{\isacharsemicolon}{\kern0pt}\ \isavar{{\isasymGamma}}\ {\isasymturnstile}\ \isactrlbold {\isasymnot}\isavar{q}{\isasymrbrakk}\ {\isasymLongrightarrow}\ \isavar{{\isasymGamma}}\ {\isasymturnstile}\ \isactrlbold {\isasymnot}\isavar{p}}%
}%
\SNIP{Hybrids-Paper-Statements:thm:gs-conv-TB-0}{%
\isakeywordONE{thm}\isamarkupfalse%
\ gs{\isacharunderscore}{\kern0pt}conv{\isacharunderscore}{\kern0pt}TB%
\isanewline%
}%
\SNIP{Hybrids-Paper-Statements:thm:gs-conv-TB-1}{%
\isa{{\isasymlbrakk}\isavar{{\isasymGamma}}\ {\isasymturnstile}\ \isavar{q}\ \isactrlbold B{\isacharsemicolon}{\kern0pt}\ \isafree{HS}\ \isavar{p}\ \isavar{q}{\isacharsemicolon}{\kern0pt}\ \isafree{W}\ \isavar{p}{\isasymrbrakk}\ {\isasymLongrightarrow}\ \isavar{{\isasymGamma}}\ {\isasymturnstile}\ \isavar{p}\ \isactrlbold B}%
}%
\SNIP{Hybrids-Paper-Statements:thm:gs-eqD1-0}{%
\isakeywordONE{thm}\isamarkupfalse%
\ gs{\isacharunderscore}{\kern0pt}eqD{\isadigit{1}}%
\isanewline%
}%
\SNIP{Hybrids-Paper-Statements:thm:gs-eqD1-1}{%
\isa{\isavar{{\isasymGamma}}\ {\isasymturnstile}\ \isafree{sEq}\ \isavar{a}\ \isavar{b}\ {\isasymLongrightarrow}\ \isavar{{\isasymGamma}}\ {\isasymturnstile}\ \isafree{sS}\ \isavar{a}}%
}%
\SNIP{Hybrids-Paper-Statements:thm:gs-eqTI-0}{%
\isakeywordONE{thm}\isamarkupfalse%
\ gs{\isacharunderscore}{\kern0pt}eqTI%
\isanewline%
}%
\SNIP{Hybrids-Paper-Statements:thm:gs-eqTI-1}{%
\isa{{\isasymlbrakk}\isavar{{\isasymGamma}}\ {\isasymturnstile}\ \isafree{sS}\ \isavar{a}{\isacharsemicolon}{\kern0pt}\ \isavar{{\isasymGamma}}\ {\isasymturnstile}\ \isafree{sS}\ \isavar{b}{\isasymrbrakk}\ {\isasymLongrightarrow}\ \isavar{{\isasymGamma}}\ {\isasymturnstile}\ \isafree{sEq}\ \isavar{a}\ \isavar{b}\ \isactrlbold B}%
}%
\SNIP{Hybrids-Paper-Statements:thm:gs-eq-refl-0}{%
\isakeywordONE{thm}\isamarkupfalse%
\ gs{\isacharunderscore}{\kern0pt}eq{\isacharunderscore}{\kern0pt}refl%
\isanewline%
}%
\SNIP{Hybrids-Paper-Statements:thm:gs-eq-refl-1}{%
\isa{\isavar{{\isasymGamma}}\ {\isasymturnstile}\ \isafree{sS}\ \isavar{a}\ {\isasymLongrightarrow}\ \isavar{{\isasymGamma}}\ {\isasymturnstile}\ \isafree{sEq}\ \isavar{a}\ \isavar{a}}%
}%
\SNIP{Hybrids-Paper-Statements:thm:gs-eq-subs-0}{%
\isakeywordONE{thm}\isamarkupfalse%
\ gs{\isacharunderscore}{\kern0pt}eq{\isacharunderscore}{\kern0pt}subs%
\isanewline%
}%
\SNIP{Hybrids-Paper-Statements:thm:gs-eq-subs-1}{%
\isa{{\isasymlbrakk}\isavar{{\isasymGamma}}\ {\isasymturnstile}\ \isafree{sEq}\ \isavar{a}\ \isavar{b}{\isacharsemicolon}{\kern0pt}\ \isavar{{\isasymGamma}}\ {\isasymturnstile}\ {\isacharbrackleft}{\kern0pt}\isavar{i}{\isasymZpinj}\isavar{a}{\isacharbrackright}{\kern0pt}\isavar{p}{\isacharsemicolon}{\kern0pt}\ \isafree{W}\ \isavar{p}{\isasymrbrakk}\ {\isasymLongrightarrow}\ \isavar{{\isasymGamma}}\ {\isasymturnstile}\ {\isacharbrackleft}{\kern0pt}\isavar{i}{\isasymZpinj}\isavar{b}{\isacharbrackright}{\kern0pt}\isavar{p}}%
}%
\SNIP{Hybrids-Paper-Statements:thm:gs-eq-sym-0}{%
\isakeywordONE{thm}\isamarkupfalse%
\ gs{\isacharunderscore}{\kern0pt}eq{\isacharunderscore}{\kern0pt}sym%
\isanewline%
}%
\SNIP{Hybrids-Paper-Statements:thm:gs-eq-sym-1}{%
\isa{\isavar{{\isasymGamma}}\ {\isasymturnstile}\ \isafree{sEq}\ \isavar{a}\ \isavar{b}\ {\isasymLongrightarrow}\ \isavar{{\isasymGamma}}\ {\isasymturnstile}\ \isafree{sEq}\ \isavar{b}\ \isavar{a}}%
}%
\SNIP{Hybrids-Paper-Statements:thm:gs-eq-trans-0}{%
\isakeywordONE{thm}\isamarkupfalse%
\ gs{\isacharunderscore}{\kern0pt}eq{\isacharunderscore}{\kern0pt}trans%
\isanewline%
}%
\SNIP{Hybrids-Paper-Statements:thm:gs-eq-trans-1}{%
\isa{{\isasymlbrakk}\isavar{{\isasymGamma}}\ {\isasymturnstile}\ \isafree{sEq}\ \isavar{a}\ \isavar{b}{\isacharsemicolon}{\kern0pt}\ \isavar{{\isasymGamma}}\ {\isasymturnstile}\ \isafree{sEq}\ \isavar{b}\ \isavar{c}{\isasymrbrakk}\ {\isasymLongrightarrow}\ \isavar{{\isasymGamma}}\ {\isasymturnstile}\ \isafree{sEq}\ \isavar{a}\ \isavar{c}}%
}%
\SNIP{Hybrids-Paper-Statements:thm:gs-iffI-0}{%
\isakeywordONE{thm}\isamarkupfalse%
\ gs{\isacharunderscore}{\kern0pt}iffI%
\isanewline%
}%
\SNIP{Hybrids-Paper-Statements:thm:gs-iffI-1}{%
\isa{{\isasymlbrakk}\isavar{{\isasymGamma}}\ {\isasymturnstile}\ \isavar{p}\ \isactrlbold B{\isacharsemicolon}{\kern0pt}\ \isavar{{\isasymGamma}}\ {\isasymturnstile}\ \isavar{q}\ \isactrlbold B{\isacharsemicolon}{\kern0pt}\ \isavar{p}\ {\isasymtriangleright}\ \isavar{{\isasymGamma}}\ {\isasymturnstile}\ \isavar{q}{\isacharsemicolon}{\kern0pt}\ \isavar{q}\ {\isasymtriangleright}\ \isavar{{\isasymGamma}}\ {\isasymturnstile}\ \isavar{p}{\isasymrbrakk}\ {\isasymLongrightarrow}\ \isavar{{\isasymGamma}}\ {\isasymturnstile}\ \isavar{p}\ \isactrlbold {\isasymlongleftrightarrow}\ \isavar{q}}%
}%
\SNIP{Hybrids-Paper-Statements:thm:gs-memS-0}{%
\isakeywordONE{thm}\isamarkupfalse%
\ gs{\isacharunderscore}{\kern0pt}memS%
\isanewline%
}%
\SNIP{Hybrids-Paper-Statements:thm:gs-memS-1}{%
\isa{{\isasymlbrakk}\isavar{{\isasymGamma}}\ {\isasymturnstile}\ \isafree{sMem}\ \isavar{x}\ \isavar{a}{\isacharsemicolon}{\kern0pt}\ \isavar{{\isasymGamma}}\ {\isasymturnstile}\ \isafree{sS}\ \isavar{a}{\isasymrbrakk}\ {\isasymLongrightarrow}\ \isavar{{\isasymGamma}}\ {\isasymturnstile}\ \isafree{sS}\ \isavar{x}}%
}%
\SNIP{Hybrids-Paper-Statements:thm:gs-memTI-0}{%
\isakeywordONE{thm}\isamarkupfalse%
\ gs{\isacharunderscore}{\kern0pt}memTI%
\isanewline%
}%
\SNIP{Hybrids-Paper-Statements:thm:gs-memTI-1}{%
\isa{{\isasymlbrakk}\isavar{{\isasymGamma}}\ {\isasymturnstile}\ \isafree{sS}\ \isavar{x}{\isacharsemicolon}{\kern0pt}\ \isavar{{\isasymGamma}}\ {\isasymturnstile}\ \isafree{sS}\ \isavar{a}{\isasymrbrakk}\ {\isasymLongrightarrow}\ \isavar{{\isasymGamma}}\ {\isasymturnstile}\ \isafree{sMem}\ \isavar{x}\ \isavar{a}\ \isactrlbold B}%
}%
\SNIP{Hybrids-Paper-Statements:thm:gs-mem-eqL-0}{%
\isakeywordONE{thm}\isamarkupfalse%
\ gs{\isacharunderscore}{\kern0pt}mem{\isacharunderscore}{\kern0pt}eqL%
\isanewline%
}%
\SNIP{Hybrids-Paper-Statements:thm:gs-mem-eqL-1}{%
\isa{{\isasymlbrakk}\isavar{{\isasymGamma}}\ {\isasymturnstile}\ \isafree{sEq}\ \isavar{x}\ \isavar{y}{\isacharsemicolon}{\kern0pt}\ \isavar{{\isasymGamma}}\ {\isasymturnstile}\ \isafree{sMem}\ \isavar{x}\ \isavar{a}{\isasymrbrakk}\ {\isasymLongrightarrow}\ \isavar{{\isasymGamma}}\ {\isasymturnstile}\ \isafree{sMem}\ \isavar{y}\ \isavar{a}}%
}%
\SNIP{Hybrids-Paper-Statements:thm:gs-mem-eqR-0}{%
\isakeywordONE{thm}\isamarkupfalse%
\ gs{\isacharunderscore}{\kern0pt}mem{\isacharunderscore}{\kern0pt}eqR%
\isanewline%
}%
\SNIP{Hybrids-Paper-Statements:thm:gs-mem-eqR-1}{%
\isa{{\isasymlbrakk}\isavar{{\isasymGamma}}\ {\isasymturnstile}\ \isafree{sEq}\ \isavar{a}\ \isavar{b}{\isacharsemicolon}{\kern0pt}\ \isavar{{\isasymGamma}}\ {\isasymturnstile}\ \isafree{sMem}\ \isavar{x}\ \isavar{a}{\isasymrbrakk}\ {\isasymLongrightarrow}\ \isavar{{\isasymGamma}}\ {\isasymturnstile}\ \isafree{sMem}\ \isavar{x}\ \isavar{b}}%
}%
\SNIP{Hybrids-Paper-Statements:thm:gs-mem-hyp-0}{%
\isakeywordONE{thm}\isamarkupfalse%
\ gs{\isacharunderscore}{\kern0pt}mem{\isacharunderscore}{\kern0pt}hyp%
\isanewline%
}%
\SNIP{Hybrids-Paper-Statements:thm:gs-mem-hyp-1}{%
\isa{{\isasymlbrakk}\isavar{c}\ {\isacharbar}{\kern0pt}{\isasymin}{\isacharbar}{\kern0pt}\ \isavar{{\isasymGamma}}{\isacharsemicolon}{\kern0pt}\ \isafree{W}\ \isavar{c}{\isasymrbrakk}\ {\isasymLongrightarrow}\ \isavar{{\isasymGamma}}\ {\isasymturnstile}\ \isavar{c}}%
}%
\SNIP{Hybrids-Paper-Statements:thm:gs-not-allE-0}{%
\isakeywordONE{thm}\isamarkupfalse%
\ gs{\isacharunderscore}{\kern0pt}not{\isacharunderscore}{\kern0pt}allE%
\isanewline%
}%
\SNIP{Hybrids-Paper-Statements:thm:gs-not-allE-1}{%
\isa{{\isasymlbrakk}\isavar{{\isasymGamma}}\ {\isasymturnstile}\ \isactrlbold {\isasymnot}\isafree{sAll}\ \isavar{f}{\isacharsemicolon}{\kern0pt}\ \isafree{sS}\ \isactrlbold v\isactrlsub {\isadigit{0}}\ {\isasymtriangleright}\ \isactrlbold {\isasymnot}{\isacharparenleft}{\kern0pt}{\isasymupharpoonleft}\isavar{f}{\isacharparenright}{\kern0pt}\ \isactrlbold {\isasymcdot}\ \isactrlbold v\isactrlsub {\isadigit{0}}\ {\isasymtriangleright}\ {\isasymupharpoonleft}\isavar{{\isasymGamma}}\ {\isasymturnstile}\ {\isasymupharpoonleft}\isavar{c}{\isasymrbrakk}\ {\isasymLongrightarrow}\ \isavar{{\isasymGamma}}\ {\isasymturnstile}\ \isavar{c}}%
}%
\SNIP{Hybrids-Paper-Statements:thm:gs-subD-0}{%
\isakeywordONE{thm}\isamarkupfalse%
\ gs{\isacharunderscore}{\kern0pt}subD%
\isanewline%
}%
\SNIP{Hybrids-Paper-Statements:thm:gs-subD-1}{%
\isa{{\isasymlbrakk}\isavar{{\isasymGamma}}\ {\isasymturnstile}\ \isaconst{sSub}\ \isavar{a}\ \isavar{b}{\isacharsemicolon}{\kern0pt}\ \isavar{{\isasymGamma}}\ {\isasymturnstile}\ \isafree{sS}\ \isavar{x}{\isacharsemicolon}{\kern0pt}\ \isavar{{\isasymGamma}}\ {\isasymturnstile}\ \isafree{sMem}\ \isavar{x}\ \isavar{a}{\isasymrbrakk}\ {\isasymLongrightarrow}\ \isavar{{\isasymGamma}}\ {\isasymturnstile}\ \isafree{sMem}\ \isavar{x}\ \isavar{b}}%
}%
\SNIP{Hybrids-Paper-Statements:thm:gs-subI-0}{%
\isakeywordONE{thm}\isamarkupfalse%
\ gs{\isacharunderscore}{\kern0pt}subI%
\isanewline%
}%
\SNIP{Hybrids-Paper-Statements:thm:gs-subI-1}{%
\isa{{\isasymlbrakk}\isaconst{wfcW}\ \isafree{W}\ \isavar{{\isasymGamma}}{\isacharsemicolon}{\kern0pt}\ \isavar{{\isasymGamma}}\ {\isasymturnstile}\ \isafree{sS}\ \isavar{a}{\isacharsemicolon}{\kern0pt}\ \isafree{W}\ \isavar{b}{\isacharsemicolon}{\kern0pt}\ {\isasymAnd}\isabound{{\isasymDelta}}\ \isabound{x}{\isachardot}{\kern0pt}\ {\isasymlbrakk}\isaconst{wfcW}\ \isafree{W}\ \isabound{{\isasymDelta}}{\isacharsemicolon}{\kern0pt}\ {\isasymAnd}\isabound{{\isasymphi}}{\isachardot}{\kern0pt}\ \isavar{{\isasymGamma}}\ {\isasymturnstile}\ \isabound{{\isasymphi}}\ {\isasymLongrightarrow}\ \isabound{{\isasymDelta}}\ {\isasymturnstile}\ \isabound{{\isasymphi}}{\isacharsemicolon}{\kern0pt}\ \isabound{{\isasymDelta}}\ {\isasymturnstile}\ \isafree{sS}\ \isabound{x}{\isacharsemicolon}{\kern0pt}\ \isabound{{\isasymDelta}}\ {\isasymturnstile}\ \isafree{sMem}\ \isabound{x}\ \isavar{a}{\isasymrbrakk}\ {\isasymLongrightarrow}\ \isabound{{\isasymDelta}}\ {\isasymturnstile}\ \isafree{sMem}\ \isabound{x}\ \isavar{b}{\isasymrbrakk}\ {\isasymLongrightarrow}\ \isavar{{\isasymGamma}}\ {\isasymturnstile}\ \isaconst{sSub}\ \isavar{a}\ \isavar{b}}%
}%
\SNIP{Hybrids-Paper-Statements:thm:gs-wpI-all-0}{%
\isakeywordONE{thm}\isamarkupfalse%
\ gs{\isacharunderscore}{\kern0pt}wpI{\isacharunderscore}{\kern0pt}all%
\isanewline%
}%
\SNIP{Hybrids-Paper-Statements:thm:gs-wpI-all-1}{%
\isa{{\isasymlbrakk}\isaconst{wfcW}\ \isafree{W}\ \isavar{{\isasymGamma}}{\isacharsemicolon}{\kern0pt}\ {\isasymAnd}\isabound{{\isasymDelta}}\ \isabound{x}{\isachardot}{\kern0pt}\ {\isasymlbrakk}\isaconst{wfcW}\ \isafree{W}\ \isabound{{\isasymDelta}}{\isacharsemicolon}{\kern0pt}\ {\isasymAnd}\isabound{{\isasymphi}}{\isachardot}{\kern0pt}\ \isavar{{\isasymGamma}}\ {\isasymturnstile}\ \isabound{{\isasymphi}}\ {\isasymLongrightarrow}\ \isabound{{\isasymDelta}}\ {\isasymturnstile}\ \isabound{{\isasymphi}}{\isacharsemicolon}{\kern0pt}\ \isabound{{\isasymDelta}}\ {\isasymturnstile}\ \isafree{sS}\ \isabound{x}{\isasymrbrakk}\ {\isasymLongrightarrow}\ \isabound{{\isasymDelta}}\ {\isasymturnstile}\ \isaconst{bsub}\ \isabound{x}\ \isavar{b}{\isasymrbrakk}\ {\isasymLongrightarrow}\ \isavar{{\isasymGamma}}\ {\isasymturnstile}\ \isafree{sAll}\ {\isacharparenleft}{\kern0pt}\isactrlbold {\isasymlambda}\isavar{b}{\isacharparenright}{\kern0pt}}%
}%
\SNIP{Hybrids-Paper-Statements:thm:gz-allE-ms-0}{%
\isakeywordONE{thm}\isamarkupfalse%
\ gz{\isacharunderscore}{\kern0pt}allE{\isacharunderscore}{\kern0pt}ms%
\isanewline%
}%
\SNIP{Hybrids-Paper-Statements:thm:gz-allE-ms-1}{%
\isa{{\isasymlbrakk}\isavar{{\isasymDelta}}\ {\isasymturnstile}\ \isaconst{gzms}\ \isavar{ts}\ {\isasymdownharpoonleft}\ \isafree{sAll}\ {\isacharparenleft}{\kern0pt}\isactrlbold {\isasymlambda}\isavar{b}{\isacharparenright}{\kern0pt}{\isacharsemicolon}{\kern0pt}\ \isavar{{\isasymDelta}}\ {\isasymturnstile}\ \isafree{sS}\ \isavar{x}{\isasymrbrakk}\ {\isasymLongrightarrow}\ \isavar{{\isasymDelta}}\ {\isasymturnstile}\ \isaconst{gzms}\ {\isacharparenleft}{\kern0pt}\isavar{x}\ {\isacharhash}{\kern0pt}\ \isavar{ts}{\isacharparenright}{\kern0pt}\ {\isasymdownharpoonleft}\ \isavar{b}}%
}%
\SNIP{Hybrids-Paper-Statements:thm:gz-allI-ms-0}{%
\isakeywordONE{thm}\isamarkupfalse%
\ gz{\isacharunderscore}{\kern0pt}allI{\isacharunderscore}{\kern0pt}ms%
\isanewline%
}%
\SNIP{Hybrids-Paper-Statements:thm:gz-allI-ms-1}{%
\isa{{\isasymlbrakk}\isaconst{wfcW}\ \isafree{W}\ \isavar{{\isasymDelta}}{\isacharsemicolon}{\kern0pt}\ {\isasymAnd}\isabound{{\isasymDelta}{\isacharprime}{\kern0pt}}\ \isabound{x}{\isachardot}{\kern0pt}\ {\isasymlbrakk}\isaconst{wfcW}\ \isafree{W}\ \isabound{{\isasymDelta}{\isacharprime}{\kern0pt}}{\isacharsemicolon}{\kern0pt}\ {\isasymAnd}\isabound{{\isasymphi}}{\isachardot}{\kern0pt}\ \isavar{{\isasymDelta}}\ {\isasymturnstile}\ \isabound{{\isasymphi}}\ {\isasymLongrightarrow}\ \isabound{{\isasymDelta}{\isacharprime}{\kern0pt}}\ {\isasymturnstile}\ \isabound{{\isasymphi}}{\isacharsemicolon}{\kern0pt}\ \isabound{{\isasymDelta}{\isacharprime}{\kern0pt}}\ {\isasymturnstile}\ \isafree{sS}\ \isabound{x}{\isasymrbrakk}\ {\isasymLongrightarrow}\ \isabound{{\isasymDelta}{\isacharprime}{\kern0pt}}\ {\isasymturnstile}\ \isaconst{gzms}\ {\isacharparenleft}{\kern0pt}\isabound{x}\ {\isacharhash}{\kern0pt}\ \isavar{ts}{\isacharparenright}{\kern0pt}\ {\isasymdownharpoonleft}\ \isavar{b}{\isasymrbrakk}\ {\isasymLongrightarrow}\ \isavar{{\isasymDelta}}\ {\isasymturnstile}\ \isaconst{gzms}\ \isavar{ts}\ {\isasymdownharpoonleft}\ \isafree{sAll}\ {\isacharparenleft}{\kern0pt}\isactrlbold {\isasymlambda}\isavar{b}{\isacharparenright}{\kern0pt}}%
}%
\SNIP{Hybrids-Paper-Statements:thm:gz-bexE-fr-0}{%
\isakeywordONE{thm}\isamarkupfalse%
\ gz{\isacharunderscore}{\kern0pt}bexE{\isacharunderscore}{\kern0pt}fr%
\isanewline%
}%
\SNIP{Hybrids-Paper-Statements:thm:gz-bexE-fr-1}{%
\isa{{\isasymlbrakk}\isaconst{wfcW}\ \isafree{W}\ \isavar{{\isasymDelta}}{\isacharsemicolon}{\kern0pt}\ \isavar{{\isasymDelta}}\ {\isasymturnstile}\ \isaconst{sBex}\ \isavar{a}\ \isavar{g}{\isacharsemicolon}{\kern0pt}\ {\isasymAnd}\isabound{{\isasymDelta}{\isacharprime}{\kern0pt}}\ \isabound{x}{\isachardot}{\kern0pt}\ {\isasymlbrakk}\isaconst{wfcW}\ \isafree{W}\ \isabound{{\isasymDelta}{\isacharprime}{\kern0pt}}{\isacharsemicolon}{\kern0pt}\ {\isasymAnd}\isabound{{\isasymphi}}{\isachardot}{\kern0pt}\ \isavar{{\isasymDelta}}\ {\isasymturnstile}\ \isabound{{\isasymphi}}\ {\isasymLongrightarrow}\ \isabound{{\isasymDelta}{\isacharprime}{\kern0pt}}\ {\isasymturnstile}\ \isabound{{\isasymphi}}{\isacharsemicolon}{\kern0pt}\ \isabound{{\isasymDelta}{\isacharprime}{\kern0pt}}\ {\isasymturnstile}\ \isafree{sS}\ \isabound{x}{\isacharsemicolon}{\kern0pt}\ \isabound{{\isasymDelta}{\isacharprime}{\kern0pt}}\ {\isasymturnstile}\ \isafree{sMem}\ \isabound{x}\ \isavar{a}{\isacharsemicolon}{\kern0pt}\ \isabound{{\isasymDelta}{\isacharprime}{\kern0pt}}\ {\isasymturnstile}\ \isavar{g}\ \isactrlbold {\isasymcdot}\ \isabound{x}{\isasymrbrakk}\ {\isasymLongrightarrow}\ \isabound{{\isasymDelta}{\isacharprime}{\kern0pt}}\ {\isasymturnstile}\ \isavar{G}{\isasymrbrakk}\ {\isasymLongrightarrow}\ \isavar{{\isasymDelta}}\ {\isasymturnstile}\ \isavar{G}}%
}%
\SNIP{Hybrids-Paper-Statements:thm:gz-exE-ms-0}{%
\isakeywordONE{thm}\isamarkupfalse%
\ gz{\isacharunderscore}{\kern0pt}exE{\isacharunderscore}{\kern0pt}ms%
\isanewline%
}%
\SNIP{Hybrids-Paper-Statements:thm:gz-exE-ms-1}{%
\isa{{\isasymlbrakk}\isaconst{wfcW}\ \isafree{W}\ \isavar{{\isasymDelta}}{\isacharsemicolon}{\kern0pt}\ \isavar{{\isasymDelta}}\ {\isasymturnstile}\ \isaconst{gzms}\ \isavar{ts}\ {\isasymdownharpoonleft}\ {\isacharparenleft}{\kern0pt}\isactrlbold {\isasymnot}\isafree{sAll}\ {\isacharparenleft}{\kern0pt}\isactrlbold {\isasymlambda}{\isacharparenleft}{\kern0pt}\isactrlbold {\isasymnot}\isavar{c}{\isacharparenright}{\kern0pt}{\isacharparenright}{\kern0pt}{\isacharparenright}{\kern0pt}{\isacharsemicolon}{\kern0pt}\ {\isasymAnd}\isabound{{\isasymDelta}{\isacharprime}{\kern0pt}}\ \isabound{x}{\isachardot}{\kern0pt}\ {\isasymlbrakk}\isaconst{wfcW}\ \isafree{W}\ \isabound{{\isasymDelta}{\isacharprime}{\kern0pt}}{\isacharsemicolon}{\kern0pt}\ {\isasymAnd}\isabound{{\isasymphi}}{\isachardot}{\kern0pt}\ \isavar{{\isasymDelta}}\ {\isasymturnstile}\ \isabound{{\isasymphi}}\ {\isasymLongrightarrow}\ \isabound{{\isasymDelta}{\isacharprime}{\kern0pt}}\ {\isasymturnstile}\ \isabound{{\isasymphi}}{\isacharsemicolon}{\kern0pt}\ \isabound{{\isasymDelta}{\isacharprime}{\kern0pt}}\ {\isasymturnstile}\ \isafree{sS}\ \isabound{x}{\isacharsemicolon}{\kern0pt}\ \isabound{{\isasymDelta}{\isacharprime}{\kern0pt}}\ {\isasymturnstile}\ \isaconst{gzms}\ {\isacharparenleft}{\kern0pt}\isabound{x}\ {\isacharhash}{\kern0pt}\ \isavar{ts}{\isacharparenright}{\kern0pt}\ {\isasymdownharpoonleft}\ \isavar{c}{\isasymrbrakk}\ {\isasymLongrightarrow}\ \isabound{{\isasymDelta}{\isacharprime}{\kern0pt}}\ {\isasymturnstile}\ \isavar{G}{\isasymrbrakk}\ {\isasymLongrightarrow}\ \isavar{{\isasymDelta}}\ {\isasymturnstile}\ \isavar{G}}%
}%
\SNIP{Hybrids-Paper-Statements:thm:gz-exI-ms-0}{%
\isakeywordONE{thm}\isamarkupfalse%
\ gz{\isacharunderscore}{\kern0pt}exI{\isacharunderscore}{\kern0pt}ms%
\isanewline%
}%
\SNIP{Hybrids-Paper-Statements:thm:gz-exI-ms-1}{%
\isa{{\isasymlbrakk}\isavar{{\isasymDelta}}\ {\isasymturnstile}\ \isaconst{gzms}\ {\isacharparenleft}{\kern0pt}\isavar{x}\ {\isacharhash}{\kern0pt}\ \isavar{ts}{\isacharparenright}{\kern0pt}\ {\isasymdownharpoonleft}\ \isavar{c}{\isacharsemicolon}{\kern0pt}\ \isavar{{\isasymDelta}}\ {\isasymturnstile}\ \isafree{sS}\ \isavar{x}{\isasymrbrakk}\ {\isasymLongrightarrow}\ \isavar{{\isasymDelta}}\ {\isasymturnstile}\ \isaconst{gzms}\ \isavar{ts}\ {\isasymdownharpoonleft}\ {\isacharparenleft}{\kern0pt}\isactrlbold {\isasymnot}\isafree{sAll}\ {\isacharparenleft}{\kern0pt}\isactrlbold {\isasymlambda}{\isacharparenleft}{\kern0pt}\isactrlbold {\isasymnot}\isavar{c}{\isacharparenright}{\kern0pt}{\isacharparenright}{\kern0pt}{\isacharparenright}{\kern0pt}}%
}%
\SNIP{Hybrids-Paper-Statements:thm:gz-ex-shape-I-0}{%
\isakeywordONE{thm}\isamarkupfalse%
\ gz{\isacharunderscore}{\kern0pt}ex{\isacharunderscore}{\kern0pt}shape{\isacharunderscore}{\kern0pt}I%
\isanewline%
}%
\SNIP{Hybrids-Paper-Statements:thm:gz-ex-shape-I-1}{%
\isa{{\isasymlbrakk}\isavar{{\isasymDelta}}\ {\isasymturnstile}\ \isaconst{bsub}\ \isavar{a}\ \isavar{c}{\isacharsemicolon}{\kern0pt}\ \isavar{{\isasymDelta}}\ {\isasymturnstile}\ \isafree{sS}\ \isavar{a}{\isasymrbrakk}\ {\isasymLongrightarrow}\ \isavar{{\isasymDelta}}\ {\isasymturnstile}\ \isactrlbold {\isasymnot}\isafree{sAll}\ {\isacharparenleft}{\kern0pt}\isactrlbold {\isasymlambda}{\isacharparenleft}{\kern0pt}\isactrlbold {\isasymnot}\isavar{c}{\isacharparenright}{\kern0pt}{\isacharparenright}{\kern0pt}}%
}%
\SNIP{Hybrids-Paper-Statements:thm:gz-ex-shape-sEx-0}{%
\isakeywordONE{thm}\isamarkupfalse%
\ gz{\isacharunderscore}{\kern0pt}ex{\isacharunderscore}{\kern0pt}shape{\isacharunderscore}{\kern0pt}sEx%
\isanewline%
}%
\SNIP{Hybrids-Paper-Statements:thm:gz-ex-shape-sEx-1}{%
\isa{\isavar{{\isasymDelta}}\ {\isasymturnstile}\ \isactrlbold {\isasymnot}\isafree{sAll}\ {\isacharparenleft}{\kern0pt}\isactrlbold {\isasymlambda}{\isacharparenleft}{\kern0pt}\isactrlbold {\isasymnot}\isavar{c}{\isacharparenright}{\kern0pt}{\isacharparenright}{\kern0pt}\ {\isasymLongrightarrow}\ \isavar{{\isasymDelta}}\ {\isasymturnstile}\ \isaconst{sEx}\ {\isacharparenleft}{\kern0pt}\isactrlbold {\isasymlambda}\isavar{c}{\isacharparenright}{\kern0pt}}%
}%
\SNIP{Hybrids-Paper-Statements:thm:gz-negI-shape-0}{%
\isakeywordONE{thm}\isamarkupfalse%
\ gz{\isacharunderscore}{\kern0pt}negI{\isacharunderscore}{\kern0pt}shape%
\isanewline%
}%
\SNIP{Hybrids-Paper-Statements:thm:gz-negI-shape-1}{%
\isa{{\isasymlbrakk}\isavar{{\isasymDelta}}\ {\isasymturnstile}\ \isavar{a}\ \isactrlbold B{\isacharsemicolon}{\kern0pt}\ \isavar{a}\ {\isasymtriangleright}\ \isavar{{\isasymDelta}}\ {\isasymturnstile}\ \isavar{b}{\isacharsemicolon}{\kern0pt}\ \isavar{a}\ {\isasymtriangleright}\ \isavar{{\isasymDelta}}\ {\isasymturnstile}\ \isactrlbold {\isasymnot}\isavar{b}{\isasymrbrakk}\ {\isasymLongrightarrow}\ \isavar{{\isasymDelta}}\ {\isasymturnstile}\ \isactrlbold {\isasymnot}\isavar{a}}%
}%
\SNIP{Hybrids-Paper-Statements:context:gml-rules-fin-0}{%
\isakeywordONE{context}\isamarkupfalse%
\ gml{\isacharunderscore}{\kern0pt}rules{\isacharunderscore}{\kern0pt}fin%
}%
\SNIP{Hybrids-Paper-Statements:thm:gml-m-finBeta-0}{%
\isakeywordONE{thm}\isamarkupfalse%
\ gml{\isacharunderscore}{\kern0pt}m{\isacharunderscore}{\kern0pt}finBeta%
\isanewline%
}%
\SNIP{Hybrids-Paper-Statements:thm:gml-m-finBeta-1}{%
\isa{{\isasymlbrakk}\isafree{Ty}\ {\isacharparenleft}{\kern0pt}\isaconst{gmlFin}\ \isavar{k}\ {\isacharhash}{\kern0pt}\ \isavar{{\isasymGamma}}{\isacharparenright}{\kern0pt}\ \isavar{C}{\isacharsemicolon}{\kern0pt}\ \isaconst{length}\ \isavar{cs}\ {\isacharequal}{\kern0pt}\ \isavar{k}{\isacharsemicolon}{\kern0pt}\ {\isasymAnd}\isabound{m}{\isachardot}{\kern0pt}\ \isabound{m}\ {\isacharless}{\kern0pt}\ \isavar{k}\ {\isasymLongrightarrow}\ \isafree{El}\ \isavar{{\isasymGamma}}\ {\isacharparenleft}{\kern0pt}\isavar{cs}\ {\isacharbang}{\kern0pt}\ \isabound{m}{\isacharparenright}{\kern0pt}\ {\isacharparenleft}{\kern0pt}\isaconst{gml{\isacharunderscore}{\kern0pt}instT}\ {\isacharparenleft}{\kern0pt}\isaconst{gmlFinEl}\ \isavar{k}\ \isabound{m}{\isacharparenright}{\kern0pt}\ \isavar{C}{\isacharparenright}{\kern0pt}{\isacharsemicolon}{\kern0pt}\ \isavar{j}\ {\isacharless}{\kern0pt}\ \isavar{k}{\isasymrbrakk}\ {\isasymLongrightarrow}\ \isafree{ElEq}\ \isavar{{\isasymGamma}}\ {\isacharparenleft}{\kern0pt}\isaconst{gmlFinRec}\ \isavar{k}\ \isavar{C}\ \isavar{cs}\ {\isacharparenleft}{\kern0pt}\isaconst{gmlFinEl}\ \isavar{k}\ \isavar{j}{\isacharparenright}{\kern0pt}{\isacharparenright}{\kern0pt}\ {\isacharparenleft}{\kern0pt}\isavar{cs}\ {\isacharbang}{\kern0pt}\ \isavar{j}{\isacharparenright}{\kern0pt}\ {\isacharparenleft}{\kern0pt}\isaconst{gml{\isacharunderscore}{\kern0pt}instT}\ {\isacharparenleft}{\kern0pt}\isaconst{gmlFinEl}\ \isavar{k}\ \isavar{j}{\isacharparenright}{\kern0pt}\ \isavar{C}{\isacharparenright}{\kern0pt}}%
}%
\SNIP{Hybrids-Paper-Statements:thm:gml-m-hyp-0}{%
\isakeywordONE{thm}\isamarkupfalse%
\ gml{\isacharunderscore}{\kern0pt}m{\isacharunderscore}{\kern0pt}hyp%
\isanewline%
}%
\SNIP{Hybrids-Paper-Statements:thm:gml-m-hyp-1}{%
\isa{\isafree{Ty}\ \isavar{{\isasymGamma}}\ \isavar{A}\ {\isasymLongrightarrow}\ \isafree{El}\ {\isacharparenleft}{\kern0pt}\isavar{A}\ {\isacharhash}{\kern0pt}\ \isavar{{\isasymGamma}}{\isacharparenright}{\kern0pt}\ {\isacharparenleft}{\kern0pt}\isaconst{gmlV}\ {\isadigit{0}}{\isacharparenright}{\kern0pt}\ {\isacharparenleft}{\kern0pt}\isaconst{gml{\isacharunderscore}{\kern0pt}liftT}\ \isavar{A}{\isacharparenright}{\kern0pt}}%
}%
\SNIP{Hybrids-Paper-Statements:thm:gml-sound-fin-0}{%
\isakeywordONE{thm}\isamarkupfalse%
\ gml{\isacharunderscore}{\kern0pt}sound{\isacharunderscore}{\kern0pt}fin%
\isanewline%
}%
\SNIP{Hybrids-Paper-Statements:thm:gml-sound-fin-1}{%
\isa{{\isasymlbrakk}\isaconst{gml{\isacharunderscore}{\kern0pt}derF}\ \isavar{n}\ \isavar{J}{\isacharsemicolon}{\kern0pt}\ {\isasymnot}\ \isavar{n}{\isasymrbrakk}\ {\isasymLongrightarrow}\ \isaconst{gml{\isacharunderscore}{\kern0pt}holds}\ \isavar{J}}%
}%
\SNIP{Hybrids-Paper-Statements:context:gz-fp-0}{%
\isakeywordONE{context}\isamarkupfalse%
\ gz{\isacharunderscore}{\kern0pt}fp%
}%
\SNIP{Hybrids-Paper-Statements:thm:gml-psat-eval-0}{%
\isakeywordONE{thm}\isamarkupfalse%
\ gml{\isacharunderscore}{\kern0pt}psat{\isacharunderscore}{\kern0pt}eval%
\isanewline%
}%
\SNIP{Hybrids-Paper-Statements:thm:gml-psat-eval-1}{%
\isa{\isaconst{gml{\isacharunderscore}{\kern0pt}psat}\ \isavar{{\isasymeta}}\ \isavar{{\isasymphi}}\ \isavar{b}\ {\isasymLongrightarrow}\ \isafree{gzv}\ {\isacharparenleft}{\kern0pt}{\isasymlambda}\isabound{i}{\isachardot}{\kern0pt}\ \isaconst{VS}\ {\isacharparenleft}{\kern0pt}\isavar{{\isasymeta}}\ \isabound{i}{\isacharparenright}{\kern0pt}{\isacharparenright}{\kern0pt}\ \isavar{{\isasymphi}}\ {\isacharparenleft}{\kern0pt}\isaconst{VN}\ {\isasymlbrace}\isavar{b}{\isasymrbrace}{\isacharparenright}{\kern0pt}}%
}%
\SNIP{Hybrids-Paper-Statements:thm:xv-AllF-0}{%
\isakeywordONE{thm}\isamarkupfalse%
\ xv{\isacharunderscore}{\kern0pt}AllF%
\isanewline%
}%
\SNIP{Hybrids-Paper-Statements:thm:xv-AllF-1}{%
\isa{{\isasymlbrakk}\isafree{gzh}\ \isavar{{\isasymrho}}\ \isavar{t}\ {\isacharparenleft}{\kern0pt}\isaconst{XK}\ {\isadigit{1}}{\isadigit{5}}\ {\isacharbrackleft}{\kern0pt}{\isacharbrackright}{\kern0pt}{\isacharparenright}{\kern0pt}{\isacharsemicolon}{\kern0pt}\ \isafree{gzv}\ {\isacharparenleft}{\kern0pt}\isaconst{case{\isacharunderscore}{\kern0pt}nat}\ {\isacharparenleft}{\kern0pt}\isaconst{VS}\ \isavar{x}{\isacharparenright}{\kern0pt}\ \isavar{{\isasymrho}}{\isacharparenright}{\kern0pt}\ {\isacharparenleft}{\kern0pt}{\isacharparenleft}{\kern0pt}{\isasymupharpoonleft}\isavar{u}{\isacharparenright}{\kern0pt}\ \isactrlbold {\isasymcdot}\ \isactrlbold v\isactrlsub {\isadigit{0}}{\isacharparenright}{\kern0pt}\ {\isacharparenleft}{\kern0pt}\isaconst{VN}\ {\isasymlbrace}\isaconst{False}{\isasymrbrace}{\isacharparenright}{\kern0pt}{\isasymrbrakk}\ {\isasymLongrightarrow}\ \isafree{gzv}\ \isavar{{\isasymrho}}\ {\isacharparenleft}{\kern0pt}\isavar{t}\ \isactrlbold {\isasymcdot}\ \isavar{u}{\isacharparenright}{\kern0pt}\ {\isacharparenleft}{\kern0pt}\isaconst{VN}\ {\isasymlbrace}\isaconst{False}{\isasymrbrace}{\isacharparenright}{\kern0pt}}%
}%
\SNIP{Hybrids-Paper-Statements:thm:xv-AllT-0}{%
\isakeywordONE{thm}\isamarkupfalse%
\ xv{\isacharunderscore}{\kern0pt}AllT%
\isanewline%
}%
\SNIP{Hybrids-Paper-Statements:thm:xv-AllT-1}{%
\isa{{\isasymlbrakk}\isafree{gzh}\ \isavar{{\isasymrho}}\ \isavar{t}\ {\isacharparenleft}{\kern0pt}\isaconst{XK}\ {\isadigit{1}}{\isadigit{5}}\ {\isacharbrackleft}{\kern0pt}{\isacharbrackright}{\kern0pt}{\isacharparenright}{\kern0pt}{\isacharsemicolon}{\kern0pt}\ {\isasymforall}\isabound{x}{\isachardot}{\kern0pt}\ \isafree{gzv}\ {\isacharparenleft}{\kern0pt}\isaconst{case{\isacharunderscore}{\kern0pt}nat}\ {\isacharparenleft}{\kern0pt}\isaconst{VS}\ \isabound{x}{\isacharparenright}{\kern0pt}\ \isavar{{\isasymrho}}{\isacharparenright}{\kern0pt}\ {\isacharparenleft}{\kern0pt}{\isacharparenleft}{\kern0pt}{\isasymupharpoonleft}\isavar{u}{\isacharparenright}{\kern0pt}\ \isactrlbold {\isasymcdot}\ \isactrlbold v\isactrlsub {\isadigit{0}}{\isacharparenright}{\kern0pt}\ {\isacharparenleft}{\kern0pt}\isaconst{VN}\ {\isasymlbrace}\isaconst{True}{\isasymrbrace}{\isacharparenright}{\kern0pt}{\isasymrbrakk}\ {\isasymLongrightarrow}\ \isafree{gzv}\ \isavar{{\isasymrho}}\ {\isacharparenleft}{\kern0pt}\isavar{t}\ \isactrlbold {\isasymcdot}\ \isavar{u}{\isacharparenright}{\kern0pt}\ {\isacharparenleft}{\kern0pt}\isaconst{VN}\ {\isasymlbrace}\isaconst{True}{\isasymrbrace}{\isacharparenright}{\kern0pt}}%
}%
\SNIP{Hybrids-Paper-Statements:thm:xv-Ch-0}{%
\isakeywordONE{thm}\isamarkupfalse%
\ xv{\isacharunderscore}{\kern0pt}Ch%
\isanewline%
}%
\SNIP{Hybrids-Paper-Statements:thm:xv-Ch-1}{%
\isa{{\isasymlbrakk}\isafree{gzh}\ \isavar{{\isasymrho}}\ \isavar{t}\ {\isacharparenleft}{\kern0pt}\isaconst{XK}\ {\isadigit{2}}{\isadigit{3}}\ {\isacharbrackleft}{\kern0pt}{\isacharbrackright}{\kern0pt}{\isacharparenright}{\kern0pt}{\isacharsemicolon}{\kern0pt}\ {\isasymforall}\isabound{x}{\isachardot}{\kern0pt}\ \isafree{gzv}\ {\isacharparenleft}{\kern0pt}\isaconst{case{\isacharunderscore}{\kern0pt}nat}\ {\isacharparenleft}{\kern0pt}\isaconst{VS}\ \isabound{x}{\isacharparenright}{\kern0pt}\ \isavar{{\isasymrho}}{\isacharparenright}{\kern0pt}\ {\isacharparenleft}{\kern0pt}{\isacharparenleft}{\kern0pt}{\isasymupharpoonleft}\isavar{u}{\isacharparenright}{\kern0pt}\ \isactrlbold {\isasymcdot}\ \isactrlbold v\isactrlsub {\isadigit{0}}{\isacharparenright}{\kern0pt}\ {\isacharparenleft}{\kern0pt}\isaconst{VN}\ {\isasymlbrace}\isavar{P}\ \isabound{x}{\isasymrbrace}{\isacharparenright}{\kern0pt}{\isacharsemicolon}{\kern0pt}\ \isavar{P}\ \isavar{x{\isadigit{0}}{\isachardot}{\kern0pt}{\isadigit{0}}}{\isasymrbrakk}\ {\isasymLongrightarrow}\ \isafree{gzv}\ \isavar{{\isasymrho}}\ {\isacharparenleft}{\kern0pt}\isavar{t}\ \isactrlbold {\isasymcdot}\ \isavar{u}{\isacharparenright}{\kern0pt}\ {\isacharparenleft}{\kern0pt}\isaconst{VS}\ {\isacharparenleft}{\kern0pt}\isafree{mch}\ \isavar{P}{\isacharparenright}{\kern0pt}{\isacharparenright}{\kern0pt}}%
}%
\SNIP{Hybrids-Paper-Statements:thm:xv-Rep-0}{%
\isakeywordONE{thm}\isamarkupfalse%
\ xv{\isacharunderscore}{\kern0pt}Rep%
\isanewline%
}%
\SNIP{Hybrids-Paper-Statements:thm:xv-Rep-1}{%
\isa{{\isasymlbrakk}\isafree{gzh}\ \isavar{{\isasymrho}}\ \isavar{t}\ {\isacharparenleft}{\kern0pt}\isaconst{XK}\ {\isadigit{2}}{\isadigit{1}}\ {\isacharbrackleft}{\kern0pt}\isavar{a}{\isacharbrackright}{\kern0pt}{\isacharparenright}{\kern0pt}{\isacharsemicolon}{\kern0pt}\ \isafree{gzv}\ \isavar{{\isasymrho}}\ \isavar{a}\ {\isacharparenleft}{\kern0pt}\isaconst{VS}\ \isavar{A}{\isacharparenright}{\kern0pt}{\isacharsemicolon}{\kern0pt}\ {\isasymforall}\isabound{x}{\isachardot}{\kern0pt}\ \isafree{mem}\ \isabound{x}\ \isavar{A}\ {\isasymlongrightarrow}\ \isafree{gzv}\ {\isacharparenleft}{\kern0pt}\isaconst{case{\isacharunderscore}{\kern0pt}nat}\ {\isacharparenleft}{\kern0pt}\isaconst{VS}\ \isabound{x}{\isacharparenright}{\kern0pt}\ \isavar{{\isasymrho}}{\isacharparenright}{\kern0pt}\ {\isacharparenleft}{\kern0pt}{\isacharparenleft}{\kern0pt}{\isasymupharpoonleft}\isavar{u}{\isacharparenright}{\kern0pt}\ \isactrlbold {\isasymcdot}\ \isactrlbold v\isactrlsub {\isadigit{0}}{\isacharparenright}{\kern0pt}\ {\isacharparenleft}{\kern0pt}\isaconst{VS}\ {\isacharparenleft}{\kern0pt}\isavar{F}\ \isabound{x}{\isacharparenright}{\kern0pt}{\isacharparenright}{\kern0pt}{\isacharsemicolon}{\kern0pt}\ {\isasymforall}\isabound{x}{\isachardot}{\kern0pt}\ {\isasymnot}\ \isafree{mem}\ \isabound{x}\ \isavar{A}\ {\isasymlongrightarrow}\ \isavar{F}\ \isabound{x}\ {\isacharequal}{\kern0pt}\ \isabound{x}{\isasymrbrakk}\ {\isasymLongrightarrow}\ \isafree{gzv}\ \isavar{{\isasymrho}}\ {\isacharparenleft}{\kern0pt}\isavar{t}\ \isactrlbold {\isasymcdot}\ \isavar{u}{\isacharparenright}{\kern0pt}\ {\isacharparenleft}{\kern0pt}\isaconst{VS}\ {\isacharparenleft}{\kern0pt}\isafree{mrep}\ \isavar{A}\ \isavar{F}{\isacharparenright}{\kern0pt}{\isacharparenright}{\kern0pt}}%
}%
\SNIP{Hybrids-Paper-Statements:thm:xv-Sep-0}{%
\isakeywordONE{thm}\isamarkupfalse%
\ xv{\isacharunderscore}{\kern0pt}Sep%
\isanewline%
}%
\SNIP{Hybrids-Paper-Statements:thm:xv-Sep-1}{%
\isa{{\isasymlbrakk}\isafree{gzh}\ \isavar{{\isasymrho}}\ \isavar{t}\ {\isacharparenleft}{\kern0pt}\isaconst{XK}\ {\isadigit{2}}{\isadigit{0}}\ {\isacharbrackleft}{\kern0pt}\isavar{a}{\isacharbrackright}{\kern0pt}{\isacharparenright}{\kern0pt}{\isacharsemicolon}{\kern0pt}\ \isafree{gzv}\ \isavar{{\isasymrho}}\ \isavar{a}\ {\isacharparenleft}{\kern0pt}\isaconst{VS}\ \isavar{A}{\isacharparenright}{\kern0pt}{\isacharsemicolon}{\kern0pt}\ {\isasymforall}\isabound{x}{\isachardot}{\kern0pt}\ \isafree{mem}\ \isabound{x}\ \isavar{A}\ {\isasymlongrightarrow}\ \isafree{gzv}\ {\isacharparenleft}{\kern0pt}\isaconst{case{\isacharunderscore}{\kern0pt}nat}\ {\isacharparenleft}{\kern0pt}\isaconst{VS}\ \isabound{x}{\isacharparenright}{\kern0pt}\ \isavar{{\isasymrho}}{\isacharparenright}{\kern0pt}\ {\isacharparenleft}{\kern0pt}{\isacharparenleft}{\kern0pt}{\isasymupharpoonleft}\isavar{u}{\isacharparenright}{\kern0pt}\ \isactrlbold {\isasymcdot}\ \isactrlbold v\isactrlsub {\isadigit{0}}{\isacharparenright}{\kern0pt}\ {\isacharparenleft}{\kern0pt}\isaconst{VN}\ {\isasymlbrace}\isavar{P}\ \isabound{x}{\isasymrbrace}{\isacharparenright}{\kern0pt}{\isacharsemicolon}{\kern0pt}\ {\isasymforall}\isabound{x}{\isachardot}{\kern0pt}\ {\isasymnot}\ \isafree{mem}\ \isabound{x}\ \isavar{A}\ {\isasymlongrightarrow}\ {\isasymnot}\ \isavar{P}\ \isabound{x}{\isasymrbrakk}\ {\isasymLongrightarrow}\ \isafree{gzv}\ \isavar{{\isasymrho}}\ {\isacharparenleft}{\kern0pt}\isavar{t}\ \isactrlbold {\isasymcdot}\ \isavar{u}{\isacharparenright}{\kern0pt}\ {\isacharparenleft}{\kern0pt}\isaconst{VS}\ {\isacharparenleft}{\kern0pt}\isafree{msep}\ \isavar{A}\ \isavar{P}{\isacharparenright}{\kern0pt}{\isacharparenright}{\kern0pt}}%
}%
\SNIP{Hybrids-Paper-Statements:context:gzf-evalA+4-0}{%
\isakeywordONE{context}\isamarkupfalse%
\ gzf{\isacharunderscore}{\kern0pt}evalA%
}%
\SNIP{Hybrids-Paper-Statements:thm:gml-psat-unique-0}{%
\isakeywordONE{thm}\isamarkupfalse%
\ gml{\isacharunderscore}{\kern0pt}psat{\isacharunderscore}{\kern0pt}unique%
\isanewline%
}%
\SNIP{Hybrids-Paper-Statements:thm:gml-psat-unique-1}{%
\isa{{\isasymlbrakk}\isaconst{gml{\isacharunderscore}{\kern0pt}psat}\ \isavar{{\isasymeta}}\ \isavar{{\isasymphi}}\ \isavar{b}{\isacharsemicolon}{\kern0pt}\ \isaconst{gml{\isacharunderscore}{\kern0pt}psat}\ \isavar{{\isasymeta}}\ \isavar{{\isasymphi}}\ \isavar{b{\isacharprime}{\kern0pt}}{\isasymrbrakk}\ {\isasymLongrightarrow}\ \isavar{b}\ {\isacharequal}{\kern0pt}\ \isavar{b{\isacharprime}{\kern0pt}}}%
}%
\SNIP{Hybrids-Paper-Statements:thm:gml-u-ctx-consistent-0}{%
\isakeywordONE{thm}\isamarkupfalse%
\ gml{\isacharunderscore}{\kern0pt}u{\isacharunderscore}{\kern0pt}ctx{\isacharunderscore}{\kern0pt}consistent%
\isanewline%
}%
\SNIP{Hybrids-Paper-Statements:thm:gml-u-ctx-consistent-1}{%
\isa{\isaconst{gml{\isacharunderscore}{\kern0pt}psat}\ \isavar{{\isasymeta}}\ \isavar{F}\ \isaconst{True}\ {\isasymLongrightarrow}\ {\isasymnot}\ \isaconst{gzJW}\ {\isacharbraceleft}{\kern0pt}{\isacharbar}{\kern0pt}\isaconst{gzS}\ \isactrlbold v\isactrlsub {\isadigit{0}}{\isacharcomma}{\kern0pt}\ \isavar{F}{\isacharbar}{\kern0pt}{\isacharbraceright}{\kern0pt}\ {\isacharparenleft}{\kern0pt}\isactrlbold {\isadigit{0}}\ \isactrlbold {\isacharequal}{\kern0pt}\ \isactrlbold {\isadigit{1}}{\isacharparenright}{\kern0pt}}%
}%
\SNIP{Hybrids-Paper-Statements:thm:gtg-A-true-0}{%
\isakeywordONE{thm}\isamarkupfalse%
\ gtg{\isacharunderscore}{\kern0pt}A{\isacharunderscore}{\kern0pt}true%
\isanewline%
}%
\SNIP{Hybrids-Paper-Statements:thm:gtg-A-true-1}{%
\isa{\isaconst{gtg{\isacharunderscore}{\kern0pt}axA}\ \isafree{mem}\ {\isasymLongrightarrow}\ \isaconst{gzTr}\ \isavar{{\isasymrho}}\ {\isacharparenleft}{\kern0pt}\isaconst{gset{\isacharunderscore}{\kern0pt}ops{\isachardot}{\kern0pt}gtg{\isacharunderscore}{\kern0pt}A}\ \isaconst{gzEq}\ \isaconst{gzMem}\ \isaconst{gzAll}{\isacharparenright}{\kern0pt}}%
}%
\SNIP{Hybrids-Paper-Statements:thm:gtg-A-true-rev1-0}{%
\isakeywordONE{thm}\isamarkupfalse%
\ gtg{\isacharunderscore}{\kern0pt}A{\isacharunderscore}{\kern0pt}true{\isacharunderscore}{\kern0pt}rev{\isadigit{1}}%
\isanewline%
}%
\SNIP{Hybrids-Paper-Statements:thm:gtg-A-true-rev1-1}{%
\isa{\isaconst{gzTr}\ {\isacharparenleft}{\kern0pt}{\isasymlambda}\isabound{i}{\isachardot}{\kern0pt}\ \isaconst{VS}\ {\isacharparenleft}{\kern0pt}\isavar{{\isasymeta}}\ \isabound{i}{\isacharparenright}{\kern0pt}{\isacharparenright}{\kern0pt}\ {\isacharparenleft}{\kern0pt}\isaconst{gset{\isacharunderscore}{\kern0pt}ops{\isachardot}{\kern0pt}gtg{\isacharunderscore}{\kern0pt}A}\ \isaconst{gzEq}\ \isaconst{gzMem}\ \isaconst{gzAll}{\isacharparenright}{\kern0pt}\ {\isasymLongrightarrow}\ {\isasymexists}\isabound{u}{\isachardot}{\kern0pt}\ \isaconst{gml{\isacharunderscore}{\kern0pt}psat}\ {\isacharparenleft}{\kern0pt}{\isasymlambda}{\isacharunderscore}{\kern0pt}{\isachardot}{\kern0pt}\ \isabound{u}{\isacharparenright}{\kern0pt}\ \isaconst{gml{\isacharunderscore}{\kern0pt}uZ}\ \isaconst{True}}%
}%
\SNIP{Hybrids-Paper-Statements:thm:gtg-T-true-0}{%
\isakeywordONE{thm}\isamarkupfalse%
\ gtg{\isacharunderscore}{\kern0pt}T{\isacharunderscore}{\kern0pt}true%
\isanewline%
}%
\SNIP{Hybrids-Paper-Statements:thm:gtg-T-true-1}{%
\isa{\isaconst{gtg{\isacharunderscore}{\kern0pt}chain}\ \isafree{mem}\ {\isacharparenleft}{\kern0pt}\isaconst{Suc}\ \isavar{k}{\isacharparenright}{\kern0pt}\ {\isasymLongrightarrow}\ \isaconst{gzTr}\ \isavar{{\isasymrho}}\ {\isacharparenleft}{\kern0pt}\isaconst{gset{\isacharunderscore}{\kern0pt}ops{\isachardot}{\kern0pt}gtg{\isacharunderscore}{\kern0pt}T}\ \isaconst{gzEq}\ \isaconst{gzMem}\ \isaconst{gzAll}\ \isavar{k}{\isacharparenright}{\kern0pt}}%
}%
\SNIP{Hybrids-Paper-Statements:thm:gtg-T-true-rev1-0}{%
\isakeywordONE{thm}\isamarkupfalse%
\ gtg{\isacharunderscore}{\kern0pt}T{\isacharunderscore}{\kern0pt}true{\isacharunderscore}{\kern0pt}rev{\isadigit{1}}%
\isanewline%
}%
\SNIP{Hybrids-Paper-Statements:thm:gtg-T-true-rev1-1}{%
\isa{\isaconst{gzTr}\ {\isacharparenleft}{\kern0pt}{\isasymlambda}\isabound{i}{\isachardot}{\kern0pt}\ \isaconst{VS}\ {\isacharparenleft}{\kern0pt}\isavar{{\isasymeta}}\ \isabound{i}{\isacharparenright}{\kern0pt}{\isacharparenright}{\kern0pt}\ {\isacharparenleft}{\kern0pt}\isaconst{gset{\isacharunderscore}{\kern0pt}ops{\isachardot}{\kern0pt}gtg{\isacharunderscore}{\kern0pt}T}\ \isaconst{gzEq}\ \isaconst{gzMem}\ \isaconst{gzAll}\ \isavar{k}{\isacharparenright}{\kern0pt}\ {\isasymLongrightarrow}\ {\isasymexists}\isabound{u}{\isachardot}{\kern0pt}\ \isaconst{gml{\isacharunderscore}{\kern0pt}psat}\ {\isacharparenleft}{\kern0pt}{\isasymlambda}{\isacharunderscore}{\kern0pt}{\isachardot}{\kern0pt}\ \isabound{u}{\isacharparenright}{\kern0pt}\ \isaconst{gml{\isacharunderscore}{\kern0pt}uZ}\ \isaconst{True}}%
}%
\SNIP{Hybrids-Paper-Statements:thm:gtg-exUF-rev-0}{%
\isakeywordONE{thm}\isamarkupfalse%
\ gtg{\isacharunderscore}{\kern0pt}exUF{\isacharunderscore}{\kern0pt}rev%
\isanewline%
}%
\SNIP{Hybrids-Paper-Statements:thm:gtg-exUF-rev-1}{%
\isa{\isaconst{gzTr}\ {\isacharparenleft}{\kern0pt}{\isasymlambda}\isabound{i}{\isachardot}{\kern0pt}\ \isaconst{VS}\ {\isacharparenleft}{\kern0pt}\isavar{{\isasymeta}}\ \isabound{i}{\isacharparenright}{\kern0pt}{\isacharparenright}{\kern0pt}\ \isaconst{gtg{\isacharunderscore}{\kern0pt}exUF}\ {\isasymLongrightarrow}\ {\isasymexists}\isabound{{\isasymeta}{\isacharprime}{\kern0pt}}{\isachardot}{\kern0pt}\ \isaconst{gml{\isacharunderscore}{\kern0pt}psat}\ \isabound{{\isasymeta}{\isacharprime}{\kern0pt}}\ \isaconst{gml{\isacharunderscore}{\kern0pt}uZF}\ \isaconst{True}}%
}%
\SNIP{Hybrids-Paper-Statements:thm:gzJW-D-0}{%
\isakeywordONE{thm}\isamarkupfalse%
\ gzJW{\isacharunderscore}{\kern0pt}D%
\isanewline%
}%
\SNIP{Hybrids-Paper-Statements:thm:gzJW-D-1}{%
\isa{{\isasymlbrakk}\isaconst{gzJW}\ \isavar{{\isasymGamma}}\ \isavar{c}{\isacharsemicolon}{\kern0pt}\ {\isasymforall}\isabound{v}{\isachardot}{\kern0pt}\ \isaconst{wftx}\ \isaconst{gzE}\ {\isacharparenleft}{\kern0pt}\isavar{{\isasymsigma}}\ \isabound{v}{\isacharparenright}{\kern0pt}{\isacharsemicolon}{\kern0pt}\ {\isasymAnd}\isabound{h}{\isachardot}{\kern0pt}\ \isabound{h}\ {\isacharbar}{\kern0pt}{\isasymin}{\isacharbar}{\kern0pt}\ \isavar{{\isasymGamma}}\ {\isasymLongrightarrow}\ \isaconst{gzTr}\ \isavar{{\isasymrho}}\ {\isacharparenleft}{\kern0pt}\isavar{{\isasymsigma}}\ {\isasymdownharpoonleft}\ \isabound{h}{\isacharparenright}{\kern0pt}{\isasymrbrakk}\ {\isasymLongrightarrow}\ \isaconst{gzTr}\ \isavar{{\isasymrho}}\ {\isacharparenleft}{\kern0pt}\isavar{{\isasymsigma}}\ {\isasymdownharpoonleft}\ \isavar{c}{\isacharparenright}{\kern0pt}}%
}%
\SNIP{Hybrids-Paper-Statements:thm:gzJW-consistent-0}{%
\isakeywordONE{thm}\isamarkupfalse%
\ gzJW{\isacharunderscore}{\kern0pt}consistent%
\isanewline%
}%
\SNIP{Hybrids-Paper-Statements:thm:gzJW-consistent-1}{%
\isa{{\isasymnot}\ \isaconst{gzJW}\ {\isacharbraceleft}{\kern0pt}{\isacharbar}{\kern0pt}{\isacharbar}{\kern0pt}{\isacharbraceright}{\kern0pt}\ {\isacharparenleft}{\kern0pt}\isactrlbold {\isadigit{0}}\ \isactrlbold {\isacharequal}{\kern0pt}\ \isactrlbold {\isadigit{1}}{\isacharparenright}{\kern0pt}}%
}%
\SNIP{Hybrids-Paper-Statements:thm:gzJW-gcalc-sig-nind-0}{%
\isakeywordONE{thm}\isamarkupfalse%
\ gzJW{\isacharunderscore}{\kern0pt}gcalc{\isacharunderscore}{\kern0pt}sig{\isacharunderscore}{\kern0pt}nind%
\isanewline%
}%
\SNIP{Hybrids-Paper-Statements:thm:gzJW-gcalc-sig-nind-1}{%
\isa{\isaconst{gcalc{\isacharunderscore}{\kern0pt}sig{\isacharunderscore}{\kern0pt}nind}\ {\isacharparenleft}{\kern0pt}\isaconst{wftx}\ \isaconst{gzE}{\isacharparenright}{\kern0pt}\ {\isacharparenleft}{\kern0pt}\isaconst{hstepx}\ \isaconst{gzE}{\isacharparenright}{\kern0pt}\ \isaconst{gzJW}}%
}%
\SNIP{Hybrids-Paper-Statements:thm:gzJW-gs-sati-0}{%
\isakeywordONE{thm}\isamarkupfalse%
\ gzJW{\isacharunderscore}{\kern0pt}gs{\isacharunderscore}{\kern0pt}sati%
\isanewline%
}%
\SNIP{Hybrids-Paper-Statements:thm:gzJW-gs-sati-1}{%
\isa{\isaconst{gzJW}\ \isavar{{\isasymGamma}}\ {\isacharparenleft}{\kern0pt}\isaconst{gzAll}\ {\isacharparenleft}{\kern0pt}\isactrlbold {\isasymlambda}{\isacharparenleft}{\kern0pt}{\isacharparenleft}{\kern0pt}{\isasymupharpoonleft}\isavar{f}{\isacharparenright}{\kern0pt}\ \isactrlbold {\isasymcdot}\ \isactrlbold v\isactrlsub {\isadigit{0}}\ \isactrlbold B{\isacharparenright}{\kern0pt}{\isacharparenright}{\kern0pt}{\isacharparenright}{\kern0pt}\ {\isasymLongrightarrow}\ \isaconst{gzJW}\ \isavar{{\isasymGamma}}\ {\isacharparenleft}{\kern0pt}\isaconst{gzAll}\ \isavar{f}\ \isactrlbold B{\isacharparenright}{\kern0pt}}%
}%
\SNIP{Hybrids-Paper-Statements:thm:gzJW-gs-sep-memD-w-0}{%
\isakeywordONE{thm}\isamarkupfalse%
\ gzJW{\isacharunderscore}{\kern0pt}gs{\isacharunderscore}{\kern0pt}sep{\isacharunderscore}{\kern0pt}memD{\isacharunderscore}{\kern0pt}w%
\isanewline%
}%
\SNIP{Hybrids-Paper-Statements:thm:gzJW-gs-sep-memD-w-1}{%
\isa{{\isasymlbrakk}\isaconst{gzw{\isacharunderscore}{\kern0pt}sepA}\ \isafree{mem}\ \isafree{memp}\ \isafree{mpair}\ \isafree{muni}\ \isafree{mpow}\ \isafree{mrep}\ \isafree{msep}\ \isafree{momg}\ \isafree{mch}\ \isafree{gzh}\ \isafree{gzv}{\isacharsemicolon}{\kern0pt}\ \isaconst{gzJW}\ \isavar{{\isasymGamma}}\ {\isacharparenleft}{\kern0pt}\isaconst{gzS}\ \isavar{a}{\isacharparenright}{\kern0pt}{\isacharsemicolon}{\kern0pt}\ \isaconst{gzJW}\ \isavar{{\isasymGamma}}\ {\isacharparenleft}{\kern0pt}\isaconst{gset{\isacharunderscore}{\kern0pt}ops{\isachardot}{\kern0pt}sBall}\ \isaconst{gzMem}\ \isaconst{gzAll}\ \isavar{a}\ {\isacharparenleft}{\kern0pt}\isactrlbold {\isasymlambda}{\isacharparenleft}{\kern0pt}{\isacharparenleft}{\kern0pt}{\isasymupharpoonleft}\isavar{f}{\isacharparenright}{\kern0pt}\ \isactrlbold {\isasymcdot}\ \isactrlbold v\isactrlsub {\isadigit{0}}\ \isactrlbold B{\isacharparenright}{\kern0pt}{\isacharparenright}{\kern0pt}{\isacharparenright}{\kern0pt}{\isacharsemicolon}{\kern0pt}\ \isaconst{gzJW}\ \isavar{{\isasymGamma}}\ {\isacharparenleft}{\kern0pt}\isaconst{gzMem}\ \isavar{x}\ {\isacharparenleft}{\kern0pt}\isaconst{gzSep}\ \isavar{a}\ \isavar{f}{\isacharparenright}{\kern0pt}{\isacharparenright}{\kern0pt}{\isasymrbrakk}\ {\isasymLongrightarrow}\ \isaconst{gzJW}\ \isavar{{\isasymGamma}}\ {\isacharparenleft}{\kern0pt}\isaconst{gzMem}\ \isavar{x}\ \isavar{a}\ \isactrlbold {\isasymand}\ \isavar{f}\ \isactrlbold {\isasymcdot}\ \isavar{x}{\isacharparenright}{\kern0pt}}%
}%
\SNIP{Hybrids-Paper-Statements:thm:gzJW-gzfW-w-0}{%
\isakeywordONE{thm}\isamarkupfalse%
\ gzJW{\isacharunderscore}{\kern0pt}gzfW{\isacharunderscore}{\kern0pt}w%
\isanewline%
}%
\SNIP{Hybrids-Paper-Statements:thm:gzJW-gzfW-w-1}{%
\isa{\isaconst{gz{\isacharunderscore}{\kern0pt}fpmodel}\ \isafree{mem}\ \isafree{memp}\ \isafree{mpair}\ \isafree{muni}\ \isafree{mpow}\ \isafree{mrep}\ \isafree{msep}\ \isafree{momg}\ \isafree{mch}\ \isafree{gzh}\ \isafree{gzv}\ {\isasymLongrightarrow}\ \isaconst{gzfW}\ \isaconst{gzS}\ \isaconst{gzEq}\ \isaconst{gzMem}\ \isaconst{gzAll}\ {\isacharparenleft}{\kern0pt}\isaconst{wftx}\ \isaconst{gzE}{\isacharparenright}{\kern0pt}\ {\isacharparenleft}{\kern0pt}\isaconst{hstepx}\ \isaconst{gzE}{\isacharparenright}{\kern0pt}\ \isaconst{gzJW}\ \isaconst{gzEmp}\ \isaconst{gzPair}\ \isaconst{gzUni}\ \isaconst{gzPow}\ \isaconst{gzSep}\ \isaconst{gzRep}\ \isaconst{gzCh}\ \isaconst{gzOmg}}%
}%
\SNIP{Hybrids-Paper-Statements:thm:gzJW-recs-0}{%
\isakeywordONE{thm}\isamarkupfalse%
\ gzJW{\isacharunderscore}{\kern0pt}recs%
\isanewline%
}%
\SNIP{Hybrids-Paper-Statements:thm:gzJW-recs-1}{%
\isa{\isaconst{gsetW{\isacharunderscore}{\kern0pt}recs}\ \isaconst{gzS}\ \isaconst{gzEq}\ \isaconst{gzMem}\ \isaconst{gzAll}\ {\isacharparenleft}{\kern0pt}\isaconst{wftx}\ \isaconst{gzE}{\isacharparenright}{\kern0pt}\ {\isacharparenleft}{\kern0pt}\isaconst{hstepx}\ \isaconst{gzE}{\isacharparenright}{\kern0pt}\ \isaconst{gzJW}}%
}%
\SNIP{Hybrids-Paper-Statements:thm:gz-All-F-0}{%
\isakeywordONE{thm}\isamarkupfalse%
\ gz{\isacharunderscore}{\kern0pt}All{\isacharunderscore}{\kern0pt}F%
\isanewline%
}%
\SNIP{Hybrids-Paper-Statements:thm:gz-All-F-1}{%
\isa{\isaconst{gzFa}\ \isavar{{\isasymrho}}\ {\isacharparenleft}{\kern0pt}\isaconst{gzAll}\ \isavar{f}{\isacharparenright}{\kern0pt}\ {\isacharequal}{\kern0pt}\ {\isacharparenleft}{\kern0pt}{\isasymexists}\isabound{x}{\isachardot}{\kern0pt}\ \isaconst{gzFa}\ {\isacharparenleft}{\kern0pt}\isaconst{case{\isacharunderscore}{\kern0pt}nat}\ {\isacharparenleft}{\kern0pt}\isaconst{VS}\ \isabound{x}{\isacharparenright}{\kern0pt}\ \isavar{{\isasymrho}}{\isacharparenright}{\kern0pt}\ {\isacharparenleft}{\kern0pt}{\isacharparenleft}{\kern0pt}{\isasymupharpoonleft}\isavar{f}{\isacharparenright}{\kern0pt}\ \isactrlbold {\isasymcdot}\ \isactrlbold v\isactrlsub {\isadigit{0}}{\isacharparenright}{\kern0pt}{\isacharparenright}{\kern0pt}}%
}%
\SNIP{Hybrids-Paper-Statements:thm:gz-All-T-0}{%
\isakeywordONE{thm}\isamarkupfalse%
\ gz{\isacharunderscore}{\kern0pt}All{\isacharunderscore}{\kern0pt}T%
\isanewline%
}%
\SNIP{Hybrids-Paper-Statements:thm:gz-All-T-1}{%
\isa{\isaconst{gzTr}\ \isavar{{\isasymrho}}\ {\isacharparenleft}{\kern0pt}\isaconst{gzAll}\ \isavar{f}{\isacharparenright}{\kern0pt}\ {\isacharequal}{\kern0pt}\ {\isacharparenleft}{\kern0pt}{\isasymforall}\isabound{x}{\isachardot}{\kern0pt}\ \isaconst{gzTr}\ {\isacharparenleft}{\kern0pt}\isaconst{case{\isacharunderscore}{\kern0pt}nat}\ {\isacharparenleft}{\kern0pt}\isaconst{VS}\ \isabound{x}{\isacharparenright}{\kern0pt}\ \isavar{{\isasymrho}}{\isacharparenright}{\kern0pt}\ {\isacharparenleft}{\kern0pt}{\isacharparenleft}{\kern0pt}{\isasymupharpoonleft}\isavar{f}{\isacharparenright}{\kern0pt}\ \isactrlbold {\isasymcdot}\ \isactrlbold v\isactrlsub {\isadigit{0}}{\isacharparenright}{\kern0pt}{\isacharparenright}{\kern0pt}}%
}%
\SNIP{Hybrids-Paper-Statements:thm:gz-Mem-TI-0}{%
\isakeywordONE{thm}\isamarkupfalse%
\ gz{\isacharunderscore}{\kern0pt}Mem{\isacharunderscore}{\kern0pt}TI%
\isanewline%
}%
\SNIP{Hybrids-Paper-Statements:thm:gz-Mem-TI-1}{%
\isa{{\isasymlbrakk}\isafree{gzv}\ \isavar{{\isasymrho}}\ \isavar{a}\ {\isacharparenleft}{\kern0pt}\isaconst{VS}\ \isavar{x}{\isacharparenright}{\kern0pt}{\isacharsemicolon}{\kern0pt}\ \isafree{gzv}\ \isavar{{\isasymrho}}\ \isavar{b}\ {\isacharparenleft}{\kern0pt}\isaconst{VS}\ \isavar{y}{\isacharparenright}{\kern0pt}{\isacharsemicolon}{\kern0pt}\ \isafree{mem}\ \isavar{x}\ \isavar{y}{\isasymrbrakk}\ {\isasymLongrightarrow}\ \isaconst{gzTr}\ \isavar{{\isasymrho}}\ {\isacharparenleft}{\kern0pt}\isaconst{gzMem}\ \isavar{a}\ \isavar{b}{\isacharparenright}{\kern0pt}}%
}%
\SNIP{Hybrids-Paper-Statements:thm:gz-SL-0}{%
\isakeywordONE{thm}\isamarkupfalse%
\ gz{\isacharunderscore}{\kern0pt}SL%
\isanewline%
}%
\SNIP{Hybrids-Paper-Statements:thm:gz-SL-1}{%
\isa{\isaconst{okV}\ \isavar{{\isasymsigma}}\ \isavar{{\isasymrho}{\isadigit{0}}{\isachardot}{\kern0pt}{\isadigit{0}}}\ \isavar{{\isasymrho}}\ {\isasymLongrightarrow}\ \isafree{gzv}\ \isavar{{\isasymrho}{\isadigit{0}}{\isachardot}{\kern0pt}{\isadigit{0}}}\ {\isacharparenleft}{\kern0pt}\isavar{{\isasymsigma}}\ {\isasymdownharpoonleft}\ \isavar{t}{\isacharparenright}{\kern0pt}\ \isavar{r}\ {\isacharequal}{\kern0pt}\ \isafree{gzv}\ \isavar{{\isasymrho}}\ \isavar{t}\ \isavar{r}}%
}%
\SNIP{Hybrids-Paper-Statements:thm:gz-app-vinst-0}{%
\isakeywordONE{thm}\isamarkupfalse%
\ gz{\isacharunderscore}{\kern0pt}app{\isacharunderscore}{\kern0pt}vinst%
\isanewline%
}%
\SNIP{Hybrids-Paper-Statements:thm:gz-app-vinst-1}{%
\isa{\isafree{gzv}\ \isavar{{\isasymrho}}\ \isavar{a}\ \isavar{c}\ {\isasymLongrightarrow}\ \isafree{gzv}\ \isavar{{\isasymrho}}\ {\isacharparenleft}{\kern0pt}\isavar{f}\ \isactrlbold {\isasymcdot}\ \isavar{a}{\isacharparenright}{\kern0pt}\ \isavar{r}\ {\isacharequal}{\kern0pt}\ \isafree{gzv}\ {\isacharparenleft}{\kern0pt}\isaconst{case{\isacharunderscore}{\kern0pt}nat}\ \isavar{c}\ \isavar{{\isasymrho}}{\isacharparenright}{\kern0pt}\ {\isacharparenleft}{\kern0pt}{\isacharparenleft}{\kern0pt}{\isasymupharpoonleft}\isavar{f}{\isacharparenright}{\kern0pt}\ \isactrlbold {\isasymcdot}\ \isactrlbold v\isactrlsub {\isadigit{0}}{\isacharparenright}{\kern0pt}\ \isavar{r}}%
}%
\SNIP{Hybrids-Paper-Statements:thm:gz-dec-pred-0}{%
\isakeywordONE{thm}\isamarkupfalse%
\ gz{\isacharunderscore}{\kern0pt}dec{\isacharunderscore}{\kern0pt}pred%
\isanewline%
}%
\SNIP{Hybrids-Paper-Statements:thm:gz-dec-pred-1}{%
\isa{{\isasymexists}\isabound{b}{\isachardot}{\kern0pt}\ \isafree{gzv}\ \isavar{{\isasymrho}{\isacharprime}{\kern0pt}}\ \isavar{t}\ {\isacharparenleft}{\kern0pt}\isaconst{VN}\ {\isasymlbrace}\isabound{b}{\isasymrbrace}{\isacharparenright}{\kern0pt}\ {\isasymLongrightarrow}\ \isafree{gzv}\ \isavar{{\isasymrho}{\isacharprime}{\kern0pt}}\ \isavar{t}\ {\isacharparenleft}{\kern0pt}\isaconst{VN}\ {\isasymlbrace}\isaconst{gzTr}\ \isavar{{\isasymrho}{\isacharprime}{\kern0pt}}\ \isavar{t}{\isasymrbrace}{\isacharparenright}{\kern0pt}}%
}%
\SNIP{Hybrids-Paper-Statements:thm:gz-sep-val-0}{%
\isakeywordONE{thm}\isamarkupfalse%
\ gz{\isacharunderscore}{\kern0pt}sep{\isacharunderscore}{\kern0pt}val%
\isanewline%
}%
\SNIP{Hybrids-Paper-Statements:thm:gz-sep-val-1}{%
\isa{{\isasymlbrakk}\isafree{gzv}\ \isavar{{\isasymrho}}\ \isavar{a}\ {\isacharparenleft}{\kern0pt}\isaconst{VS}\ \isavar{A}{\isacharparenright}{\kern0pt}{\isacharsemicolon}{\kern0pt}\ \isaconst{gzTr}\ \isavar{{\isasymrho}}\ {\isacharparenleft}{\kern0pt}\isaconst{gset{\isacharunderscore}{\kern0pt}ops{\isachardot}{\kern0pt}sBall}\ \isaconst{gzMem}\ \isaconst{gzAll}\ \isavar{a}\ {\isacharparenleft}{\kern0pt}\isactrlbold {\isasymlambda}{\isacharparenleft}{\kern0pt}{\isacharparenleft}{\kern0pt}{\isasymupharpoonleft}\isavar{f}{\isacharparenright}{\kern0pt}\ \isactrlbold {\isasymcdot}\ \isactrlbold v\isactrlsub {\isadigit{0}}\ \isactrlbold B{\isacharparenright}{\kern0pt}{\isacharparenright}{\kern0pt}{\isacharparenright}{\kern0pt}{\isasymrbrakk}\ {\isasymLongrightarrow}\ \isafree{gzv}\ \isavar{{\isasymrho}}\ {\isacharparenleft}{\kern0pt}\isaconst{gzSep}\ \isavar{a}\ \isavar{f}{\isacharparenright}{\kern0pt}\ {\isacharparenleft}{\kern0pt}\isaconst{VS}\ {\isacharparenleft}{\kern0pt}\isafree{msep}\ \isavar{A}\ {\isacharparenleft}{\kern0pt}\isaconst{gzSepP}\ \isavar{{\isasymrho}}\ \isavar{A}\ \isavar{f}{\isacharparenright}{\kern0pt}{\isacharparenright}{\kern0pt}{\isacharparenright}{\kern0pt}}%
}%
\SNIP{Hybrids-Paper-Statements:thm:gz-sig-model-0}{%
\isakeywordONE{thm}\isamarkupfalse%
\ gz{\isacharunderscore}{\kern0pt}sig{\isacharunderscore}{\kern0pt}model%
\isanewline%
}%
\SNIP{Hybrids-Paper-Statements:thm:gz-sig-model-1}{%
\isa{\isaconst{sig{\isacharunderscore}{\kern0pt}model}\ {\isacharparenleft}{\kern0pt}\isaconst{wftx}\ \isaconst{gzE}{\isacharparenright}{\kern0pt}\ {\isacharparenleft}{\kern0pt}\isaconst{hstepx}\ \isaconst{gzE}{\isacharparenright}{\kern0pt}\ \isaconst{local{\isachardot}{\kern0pt}gzM}}%
}%
\SNIP{Hybrids-Paper-Statements:thm:gz-wmodel-core-of-0}{%
\isakeywordONE{thm}\isamarkupfalse%
\ gz{\isacharunderscore}{\kern0pt}wmodel{\isacharunderscore}{\kern0pt}core{\isacharunderscore}{\kern0pt}of%
\isanewline%
}%
\SNIP{Hybrids-Paper-Statements:thm:gz-wmodel-core-of-1}{%
\isa{\isaconst{zf{\isacharunderscore}{\kern0pt}model{\isacharunderscore}{\kern0pt}core}\ \isafree{mem}\ \isafree{memp}\ \isafree{mpair}\ \isafree{muni}\ \isafree{mpow}\ \isafree{mrep}\ \isafree{msep}\ \isafree{mch}\ {\isasymLongrightarrow}\ \isaconst{gz{\isacharunderscore}{\kern0pt}fpmodel{\isacharunderscore}{\kern0pt}core}\ \isafree{mem}\ \isafree{memp}\ \isafree{mpair}\ \isafree{muni}\ \isafree{mpow}\ \isafree{mrep}\ \isafree{msep}\ \isafree{momg}\ \isafree{mch}\ \isafree{gzh}\ \isafree{gzv}}%
}%
\SNIP{Hybrids-Paper-Statements:thm:gz-wmodel-parts-0}{%
\isakeywordONE{thm}\isamarkupfalse%
\ gz{\isacharunderscore}{\kern0pt}wmodel{\isacharunderscore}{\kern0pt}parts%
\isanewline%
}%
\SNIP{Hybrids-Paper-Statements:thm:gz-wmodel-parts-1}{%
\isa{\isaconst{gz{\isacharunderscore}{\kern0pt}fpmodel}\ \isafree{mem}\ \isafree{memp}\ \isafree{mpair}\ \isafree{muni}\ \isafree{mpow}\ \isafree{mrep}\ \isafree{msep}\ \isafree{momg}\ \isafree{mch}\ \isafree{gzh}\ \isafree{gzv}\ {\isasymLongrightarrow}\ \isaconst{gz{\isacharunderscore}{\kern0pt}fpmodel{\isacharunderscore}{\kern0pt}core}\ \isafree{mem}\ \isafree{memp}\ \isafree{mpair}\ \isafree{muni}\ \isafree{mpow}\ \isafree{mrep}\ \isafree{msep}\ \isafree{momg}\ \isafree{mch}\ \isafree{gzh}\ \isafree{gzv}\isasep\isanewline%
}%
\SNIP{Hybrids-Paper-Statements:thm:gz-wmodel-parts-2}{%
\isaconst{gz{\isacharunderscore}{\kern0pt}fpmodel}\ \isafree{mem}\ \isafree{memp}\ \isafree{mpair}\ \isafree{muni}\ \isafree{mpow}\ \isafree{mrep}\ \isafree{msep}\ \isafree{momg}\ \isafree{mch}\ \isafree{gzh}\ \isafree{gzv}\ {\isasymLongrightarrow}\ \isaconst{zm{\isacharunderscore}{\kern0pt}inf}\ \isafree{mem}\ \isafree{memp}\ \isafree{mpair}\ \isafree{muni}\ \isafree{momg}}%
}%
\SNIP{Hybrids-Paper-Statements:thm:gzf-ent-gzJW-fin-0}{%
\isakeywordONE{thm}\isamarkupfalse%
\ gzf{\isacharunderscore}{\kern0pt}ent{\isacharunderscore}{\kern0pt}gzJW{\isacharunderscore}{\kern0pt}fin%
\isanewline%
}%
\SNIP{Hybrids-Paper-Statements:thm:gzf-ent-gzJW-fin-1}{%
\isa{{\isasymlbrakk}\isaconst{zf{\isacharunderscore}{\kern0pt}model{\isacharunderscore}{\kern0pt}core}\ \isafree{mem}\ \isafree{memp}\ \isafree{mpair}\ \isafree{muni}\ \isafree{mpow}\ \isafree{mrep}\ \isafree{msep}\ \isafree{mch}{\isacharsemicolon}{\kern0pt}\ \isaconst{PInf}\ {\isasymnotin}\ \isavar{gp}{\isacharsemicolon}{\kern0pt}\ \isaconst{gzf{\isacharunderscore}{\kern0pt}ent}\ \isavar{gp}\ \isavar{{\isasymGamma}}\ \isavar{c}{\isasymrbrakk}\ {\isasymLongrightarrow}\ \isaconst{gzJW}\ \isavar{{\isasymGamma}}\ \isavar{c}}%
}%
\SNIP{Hybrids-Paper-Statements:thm:gzf-ent-gzJW-fin-w-0}{%
\isakeywordONE{thm}\isamarkupfalse%
\ gzf{\isacharunderscore}{\kern0pt}ent{\isacharunderscore}{\kern0pt}gzJW{\isacharunderscore}{\kern0pt}fin{\isacharunderscore}{\kern0pt}w%
\isanewline%
}%
\SNIP{Hybrids-Paper-Statements:thm:gzf-ent-gzJW-fin-w-1}{%
\isa{{\isasymlbrakk}\isaconst{gz{\isacharunderscore}{\kern0pt}fpmodel{\isacharunderscore}{\kern0pt}core}\ \isafree{mem}\ \isafree{memp}\ \isafree{mpair}\ \isafree{muni}\ \isafree{mpow}\ \isafree{mrep}\ \isafree{msep}\ \isafree{momg}\ \isafree{mch}\ \isafree{gzh}\ \isafree{gzv}{\isacharsemicolon}{\kern0pt}\ \isaconst{PInf}\ {\isasymnotin}\ \isavar{gp}{\isacharsemicolon}{\kern0pt}\ \isaconst{gzf{\isacharunderscore}{\kern0pt}ent}\ \isavar{gp}\ \isavar{{\isasymGamma}}\ \isavar{c}{\isasymrbrakk}\ {\isasymLongrightarrow}\ \isaconst{gzJW}\ \isavar{{\isasymGamma}}\ \isavar{c}}%
}%
\SNIP{Hybrids-Paper-Statements:thm:gzf-ent-gzJW-w-0}{%
\isakeywordONE{thm}\isamarkupfalse%
\ gzf{\isacharunderscore}{\kern0pt}ent{\isacharunderscore}{\kern0pt}gzJW{\isacharunderscore}{\kern0pt}w%
\isanewline%
}%
\SNIP{Hybrids-Paper-Statements:thm:gzf-ent-gzJW-w-1}{%
\isa{{\isasymlbrakk}\isaconst{gz{\isacharunderscore}{\kern0pt}fpmodel}\ \isafree{mem}\ \isafree{memp}\ \isafree{mpair}\ \isafree{muni}\ \isafree{mpow}\ \isafree{mrep}\ \isafree{msep}\ \isafree{momg}\ \isafree{mch}\ \isafree{gzh}\ \isafree{gzv}{\isacharsemicolon}{\kern0pt}\ \isaconst{gzf{\isacharunderscore}{\kern0pt}ent}\ \isavar{gp}\ \isavar{{\isasymGamma}}\ \isavar{c}{\isasymrbrakk}\ {\isasymLongrightarrow}\ \isaconst{gzJW}\ \isavar{{\isasymGamma}}\ \isavar{c}}%
}%
\SNIP{Hybrids-Paper-Statements:thm:gzf-sound-fin-0}{%
\isakeywordONE{thm}\isamarkupfalse%
\ gzf{\isacharunderscore}{\kern0pt}sound{\isacharunderscore}{\kern0pt}fin%
\isanewline%
}%
\SNIP{Hybrids-Paper-Statements:thm:gzf-sound-fin-1}{%
\isa{{\isasymlbrakk}\isaconst{zf{\isacharunderscore}{\kern0pt}model{\isacharunderscore}{\kern0pt}core}\ \isafree{mem}\ \isafree{memp}\ \isafree{mpair}\ \isafree{muni}\ \isafree{mpow}\ \isafree{mrep}\ \isafree{msep}\ \isafree{mch}{\isacharsemicolon}{\kern0pt}\ \isaconst{PInf}\ {\isasymnotin}\ \isavar{gp}{\isasymrbrakk}\ {\isasymLongrightarrow}\ {\isasymnot}\ \isaconst{gzf{\isacharunderscore}{\kern0pt}ent}\ \isavar{gp}\ {\isacharbraceleft}{\kern0pt}{\isacharbar}{\kern0pt}{\isacharbar}{\kern0pt}{\isacharbraceright}{\kern0pt}\ {\isacharparenleft}{\kern0pt}\isactrlbold {\isadigit{0}}\ \isactrlbold {\isacharequal}{\kern0pt}\ \isactrlbold {\isadigit{1}}{\isacharparenright}{\kern0pt}}%
}%
\SNIP{Hybrids-Paper-Statements:thm:gzf-sound-w-0}{%
\isakeywordONE{thm}\isamarkupfalse%
\ gzf{\isacharunderscore}{\kern0pt}sound{\isacharunderscore}{\kern0pt}w%
\isanewline%
}%
\SNIP{Hybrids-Paper-Statements:thm:gzf-sound-w-1}{%
\isa{\isaconst{gz{\isacharunderscore}{\kern0pt}fpmodel}\ \isafree{mem}\ \isafree{memp}\ \isafree{mpair}\ \isafree{muni}\ \isafree{mpow}\ \isafree{mrep}\ \isafree{msep}\ \isafree{momg}\ \isafree{mch}\ \isafree{gzh}\ \isafree{gzv}\ {\isasymLongrightarrow}\ {\isasymnot}\ \isaconst{gzf{\isacharunderscore}{\kern0pt}ent}\ \isavar{gp}\ {\isacharbraceleft}{\kern0pt}{\isacharbar}{\kern0pt}{\isacharbar}{\kern0pt}{\isacharbraceright}{\kern0pt}\ {\isacharparenleft}{\kern0pt}\isactrlbold {\isadigit{0}}\ \isactrlbold {\isacharequal}{\kern0pt}\ \isactrlbold {\isadigit{1}}{\isacharparenright}{\kern0pt}}%
}%
\SNIP{Hybrids-Paper-Statements:thm:gzw-ch-of-0}{%
\isakeywordONE{thm}\isamarkupfalse%
\ gzw{\isacharunderscore}{\kern0pt}ch{\isacharunderscore}{\kern0pt}of%
\isanewline%
}%
\SNIP{Hybrids-Paper-Statements:thm:gzw-ch-of-1}{%
\isa{\isaconst{zm{\isacharunderscore}{\kern0pt}choice}\ \isafree{mch}\ {\isasymLongrightarrow}\ \isaconst{gzw{\isacharunderscore}{\kern0pt}chA}\ \isafree{mem}\ \isafree{memp}\ \isafree{mpair}\ \isafree{muni}\ \isafree{mpow}\ \isafree{mrep}\ \isafree{msep}\ \isafree{momg}\ \isafree{mch}\ \isafree{gzh}\ \isafree{gzv}}%
}%
\SNIP{Hybrids-Paper-Statements:thm:gzw-found-dec-of-0}{%
\isakeywordONE{thm}\isamarkupfalse%
\ gzw{\isacharunderscore}{\kern0pt}found{\isacharunderscore}{\kern0pt}dec{\isacharunderscore}{\kern0pt}of%
\isanewline%
}%
\SNIP{Hybrids-Paper-Statements:thm:gzw-found-dec-of-1}{%
\isa{\isaconst{zm{\isacharunderscore}{\kern0pt}base}\ \isafree{mem}\ {\isasymLongrightarrow}\ \isaconst{gzw{\isacharunderscore}{\kern0pt}found{\isacharunderscore}{\kern0pt}decA}\ \isafree{mem}\ \isafree{memp}\ \isafree{mpair}\ \isafree{muni}\ \isafree{mpow}\ \isafree{mrep}\ \isafree{msep}\ \isafree{momg}\ \isafree{mch}\ \isafree{gzh}\ \isafree{gzv}}%
}%
\SNIP{Hybrids-Paper-Statements:thm:gzw-found-of-0}{%
\isakeywordONE{thm}\isamarkupfalse%
\ gzw{\isacharunderscore}{\kern0pt}found{\isacharunderscore}{\kern0pt}of%
\isanewline%
}%
\SNIP{Hybrids-Paper-Statements:thm:gzw-found-of-1}{%
\isa{\isaconst{zm{\isacharunderscore}{\kern0pt}base}\ \isafree{mem}\ {\isasymLongrightarrow}\ \isaconst{gzw{\isacharunderscore}{\kern0pt}foundA}\ \isafree{mem}\ \isafree{memp}\ \isafree{mpair}\ \isafree{muni}\ \isafree{mpow}\ \isafree{mrep}\ \isafree{msep}\ \isafree{momg}\ \isafree{mch}\ \isafree{gzh}\ \isafree{gzv}}%
}%
\SNIP{Hybrids-Paper-Statements:thm:gzw-rep-of-0}{%
\isakeywordONE{thm}\isamarkupfalse%
\ gzw{\isacharunderscore}{\kern0pt}rep{\isacharunderscore}{\kern0pt}of%
\isanewline%
}%
\SNIP{Hybrids-Paper-Statements:thm:gzw-rep-of-1}{%
\isa{\isaconst{zm{\isacharunderscore}{\kern0pt}rep}\ \isafree{mem}\ \isafree{mrep}\ {\isasymLongrightarrow}\ \isaconst{gzw{\isacharunderscore}{\kern0pt}repA}\ \isafree{mem}\ \isafree{memp}\ \isafree{mpair}\ \isafree{muni}\ \isafree{mpow}\ \isafree{mrep}\ \isafree{msep}\ \isafree{momg}\ \isafree{mch}\ \isafree{gzh}\ \isafree{gzv}}%
}%
\SNIP{Hybrids-Paper-Statements:thm:gzw-sep-of-0}{%
\isakeywordONE{thm}\isamarkupfalse%
\ gzw{\isacharunderscore}{\kern0pt}sep{\isacharunderscore}{\kern0pt}of%
\isanewline%
}%
\SNIP{Hybrids-Paper-Statements:thm:gzw-sep-of-1}{%
\isa{\isaconst{zm{\isacharunderscore}{\kern0pt}sep}\ \isafree{mem}\ \isafree{msep}\ {\isasymLongrightarrow}\ \isaconst{gzw{\isacharunderscore}{\kern0pt}sepA}\ \isafree{mem}\ \isafree{memp}\ \isafree{mpair}\ \isafree{muni}\ \isafree{mpow}\ \isafree{mrep}\ \isafree{msep}\ \isafree{momg}\ \isafree{mch}\ \isafree{gzh}\ \isafree{gzv}}%
}%
\SNIP{Hybrids-Paper-Statements:context:gml-rules-0}{%
\isakeywordONE{context}\isamarkupfalse%
\ gml{\isacharunderscore}{\kern0pt}rules%
}%
\SNIP{Hybrids-Paper-Statements:thm:gml-sound-0}{%
\isakeywordONE{thm}\isamarkupfalse%
\ gml{\isacharunderscore}{\kern0pt}sound%
\isanewline%
}%
\SNIP{Hybrids-Paper-Statements:thm:gml-sound-1}{%
\isa{\isaconst{gml{\isacharunderscore}{\kern0pt}derF}\ \isavar{n}\ \isavar{J}\ {\isasymLongrightarrow}\ \isaconst{gml{\isacharunderscore}{\kern0pt}holds}\ \isavar{J}}%
}%
\SNIP{Hybrids-Paper-Statements:context:gml-jfin-0}{%
\isakeywordONE{context}\isamarkupfalse%
\ gml{\isacharunderscore}{\kern0pt}jfin%
}%
\SNIP{Hybrids-Paper-Statements:thm:gml-s-fin-rules-0}{%
\isakeywordONE{thm}\isamarkupfalse%
\ gml{\isacharunderscore}{\kern0pt}s{\isacharunderscore}{\kern0pt}fin{\isacharunderscore}{\kern0pt}rules%
\isanewline%
}%
\SNIP{Hybrids-Paper-Statements:thm:gml-s-fin-rules-1}{%
\isa{\isaconst{gml{\isacharunderscore}{\kern0pt}Ty}\ \isavar{{\isasymGamma}}\ {\isacharparenleft}{\kern0pt}\isafree{jFin}\ \isavar{k}{\isacharparenright}{\kern0pt}\isasep\isanewline%
}%
\SNIP{Hybrids-Paper-Statements:thm:gml-s-fin-rules-2}{%
\isavar{m}\ {\isacharless}{\kern0pt}\ \isavar{k}\ {\isasymLongrightarrow}\ \isaconst{gml{\isacharunderscore}{\kern0pt}El}\ \isavar{{\isasymGamma}}\ {\isacharparenleft}{\kern0pt}\isafree{jFinEl}\ \isavar{k}\ \isavar{m}{\isacharparenright}{\kern0pt}\ {\isacharparenleft}{\kern0pt}\isafree{jFin}\ \isavar{k}{\isacharparenright}{\kern0pt}\isasep\isanewline%
}%
\SNIP{Hybrids-Paper-Statements:thm:gml-s-fin-rules-3}{%
{\isasymlbrakk}\isaconst{gml{\isacharunderscore}{\kern0pt}Ty}\ {\isacharparenleft}{\kern0pt}\isafree{jFin}\ \isavar{k}\ {\isacharhash}{\kern0pt}\ \isavar{{\isasymGamma}}{\isacharparenright}{\kern0pt}\ \isavar{C}{\isacharsemicolon}{\kern0pt}\ \isaconst{length}\ \isavar{cs}\ {\isacharequal}{\kern0pt}\ \isavar{k}{\isacharsemicolon}{\kern0pt}\ {\isasymAnd}\isabound{m}{\isachardot}{\kern0pt}\ \isabound{m}\ {\isacharless}{\kern0pt}\ \isavar{k}\ {\isasymLongrightarrow}\ \isaconst{gml{\isacharunderscore}{\kern0pt}El}\ \isavar{{\isasymGamma}}\ {\isacharparenleft}{\kern0pt}\isavar{cs}\ {\isacharbang}{\kern0pt}\ \isabound{m}{\isacharparenright}{\kern0pt}\ {\isacharparenleft}{\kern0pt}\isafree{jiT}\ {\isacharparenleft}{\kern0pt}\isafree{jFinEl}\ \isavar{k}\ \isabound{m}{\isacharparenright}{\kern0pt}\ \isavar{C}{\isacharparenright}{\kern0pt}{\isacharsemicolon}{\kern0pt}\ \isaconst{gml{\isacharunderscore}{\kern0pt}El}\ \isavar{{\isasymGamma}}\ \isavar{c}\ {\isacharparenleft}{\kern0pt}\isafree{jFin}\ \isavar{k}{\isacharparenright}{\kern0pt}{\isasymrbrakk}\ {\isasymLongrightarrow}\ \isaconst{gml{\isacharunderscore}{\kern0pt}El}\ \isavar{{\isasymGamma}}\ {\isacharparenleft}{\kern0pt}\isafree{jFinRec}\ \isavar{k}\ \isavar{C}\ \isavar{cs}\ \isavar{c}{\isacharparenright}{\kern0pt}\ {\isacharparenleft}{\kern0pt}\isafree{jiT}\ \isavar{c}\ \isavar{C}{\isacharparenright}{\kern0pt}\isasep\isanewline%
}%
\SNIP{Hybrids-Paper-Statements:thm:gml-s-fin-rules-4}{%
{\isasymlbrakk}\isaconst{gml{\isacharunderscore}{\kern0pt}Ty}\ {\isacharparenleft}{\kern0pt}\isafree{jFin}\ \isavar{k}\ {\isacharhash}{\kern0pt}\ \isavar{{\isasymGamma}}{\isacharparenright}{\kern0pt}\ \isavar{C}{\isacharsemicolon}{\kern0pt}\ \isaconst{gml{\isacharunderscore}{\kern0pt}TyEq}\ {\isacharparenleft}{\kern0pt}\isafree{jFin}\ \isavar{k}\ {\isacharhash}{\kern0pt}\ \isavar{{\isasymGamma}}{\isacharparenright}{\kern0pt}\ \isavar{C}\ \isavar{C{\isacharprime}{\kern0pt}}{\isacharsemicolon}{\kern0pt}\ \isaconst{length}\ \isavar{cs}\ {\isacharequal}{\kern0pt}\ \isavar{k}{\isacharsemicolon}{\kern0pt}\ \isaconst{length}\ \isavar{cs{\isacharprime}{\kern0pt}}\ {\isacharequal}{\kern0pt}\ \isavar{k}{\isacharsemicolon}{\kern0pt}\ {\isasymAnd}\isabound{m}{\isachardot}{\kern0pt}\ \isabound{m}\ {\isacharless}{\kern0pt}\ \isavar{k}\ {\isasymLongrightarrow}\ \isaconst{gml{\isacharunderscore}{\kern0pt}ElEq}\ \isavar{{\isasymGamma}}\ {\isacharparenleft}{\kern0pt}\isavar{cs}\ {\isacharbang}{\kern0pt}\ \isabound{m}{\isacharparenright}{\kern0pt}\ {\isacharparenleft}{\kern0pt}\isavar{cs{\isacharprime}{\kern0pt}}\ {\isacharbang}{\kern0pt}\ \isabound{m}{\isacharparenright}{\kern0pt}\ {\isacharparenleft}{\kern0pt}\isafree{jiT}\ {\isacharparenleft}{\kern0pt}\isafree{jFinEl}\ \isavar{k}\ \isabound{m}{\isacharparenright}{\kern0pt}\ \isavar{C}{\isacharparenright}{\kern0pt}{\isacharsemicolon}{\kern0pt}\ \isaconst{gml{\isacharunderscore}{\kern0pt}ElEq}\ \isavar{{\isasymGamma}}\ \isavar{c}\ \isavar{c{\isacharprime}{\kern0pt}}\ {\isacharparenleft}{\kern0pt}\isafree{jFin}\ \isavar{k}{\isacharparenright}{\kern0pt}{\isasymrbrakk}\ {\isasymLongrightarrow}\ \isaconst{gml{\isacharunderscore}{\kern0pt}ElEq}\ \isavar{{\isasymGamma}}\ {\isacharparenleft}{\kern0pt}\isafree{jFinRec}\ \isavar{k}\ \isavar{C}\ \isavar{cs}\ \isavar{c}{\isacharparenright}{\kern0pt}\ {\isacharparenleft}{\kern0pt}\isafree{jFinRec}\ \isavar{k}\ \isavar{C{\isacharprime}{\kern0pt}}\ \isavar{cs{\isacharprime}{\kern0pt}}\ \isavar{c{\isacharprime}{\kern0pt}}{\isacharparenright}{\kern0pt}\ {\isacharparenleft}{\kern0pt}\isafree{jiT}\ \isavar{c}\ \isavar{C}{\isacharparenright}{\kern0pt}\isasep\isanewline%
}%
\SNIP{Hybrids-Paper-Statements:thm:gml-s-fin-rules-5}{%
{\isasymlbrakk}\isaconst{gml{\isacharunderscore}{\kern0pt}Ty}\ {\isacharparenleft}{\kern0pt}\isafree{jFin}\ \isavar{k}\ {\isacharhash}{\kern0pt}\ \isavar{{\isasymGamma}}{\isacharparenright}{\kern0pt}\ \isavar{C}{\isacharsemicolon}{\kern0pt}\ \isaconst{length}\ \isavar{cs}\ {\isacharequal}{\kern0pt}\ \isavar{k}{\isacharsemicolon}{\kern0pt}\ {\isasymAnd}\isabound{m}{\isachardot}{\kern0pt}\ \isabound{m}\ {\isacharless}{\kern0pt}\ \isavar{k}\ {\isasymLongrightarrow}\ \isaconst{gml{\isacharunderscore}{\kern0pt}El}\ \isavar{{\isasymGamma}}\ {\isacharparenleft}{\kern0pt}\isavar{cs}\ {\isacharbang}{\kern0pt}\ \isabound{m}{\isacharparenright}{\kern0pt}\ {\isacharparenleft}{\kern0pt}\isafree{jiT}\ {\isacharparenleft}{\kern0pt}\isafree{jFinEl}\ \isavar{k}\ \isabound{m}{\isacharparenright}{\kern0pt}\ \isavar{C}{\isacharparenright}{\kern0pt}{\isacharsemicolon}{\kern0pt}\ \isavar{j}\ {\isacharless}{\kern0pt}\ \isavar{k}{\isasymrbrakk}\ {\isasymLongrightarrow}\ \isaconst{gml{\isacharunderscore}{\kern0pt}ElEq}\ \isavar{{\isasymGamma}}\ {\isacharparenleft}{\kern0pt}\isafree{jFinRec}\ \isavar{k}\ \isavar{C}\ \isavar{cs}\ {\isacharparenleft}{\kern0pt}\isafree{jFinEl}\ \isavar{k}\ \isavar{j}{\isacharparenright}{\kern0pt}{\isacharparenright}{\kern0pt}\ {\isacharparenleft}{\kern0pt}\isavar{cs}\ {\isacharbang}{\kern0pt}\ \isavar{j}{\isacharparenright}{\kern0pt}\ {\isacharparenleft}{\kern0pt}\isafree{jiT}\ {\isacharparenleft}{\kern0pt}\isafree{jFinEl}\ \isavar{k}\ \isavar{j}{\isacharparenright}{\kern0pt}\ \isavar{C}{\isacharparenright}{\kern0pt}}%
}%
\SNIP{Hybrids-Paper-Statements:context:gml-jid-0}{%
\isakeywordONE{context}\isamarkupfalse%
\ gml{\isacharunderscore}{\kern0pt}jid%
}%
\SNIP{Hybrids-Paper-Statements:thm:gml-s-id-rules-0}{%
\isakeywordONE{thm}\isamarkupfalse%
\ gml{\isacharunderscore}{\kern0pt}s{\isacharunderscore}{\kern0pt}id{\isacharunderscore}{\kern0pt}rules%
\isanewline%
}%
\SNIP{Hybrids-Paper-Statements:thm:gml-s-id-rules-1}{%
\isa{{\isasymlbrakk}\isaconst{gml{\isacharunderscore}{\kern0pt}Ty}\ \isavar{{\isasymGamma}}\ \isavar{A}{\isacharsemicolon}{\kern0pt}\ \isaconst{gml{\isacharunderscore}{\kern0pt}El}\ \isavar{{\isasymGamma}}\ \isavar{a}\ \isavar{A}{\isacharsemicolon}{\kern0pt}\ \isaconst{gml{\isacharunderscore}{\kern0pt}El}\ \isavar{{\isasymGamma}}\ \isavar{b}\ \isavar{A}{\isasymrbrakk}\ {\isasymLongrightarrow}\ \isaconst{gml{\isacharunderscore}{\kern0pt}Ty}\ \isavar{{\isasymGamma}}\ {\isacharparenleft}{\kern0pt}\isafree{jId}\ \isavar{A}\ \isavar{a}\ \isavar{b}{\isacharparenright}{\kern0pt}\isasep\isanewline%
}%
\SNIP{Hybrids-Paper-Statements:thm:gml-s-id-rules-2}{%
{\isasymlbrakk}\isaconst{gml{\isacharunderscore}{\kern0pt}TyEq}\ \isavar{{\isasymGamma}}\ \isavar{A}\ \isavar{A{\isacharprime}{\kern0pt}}{\isacharsemicolon}{\kern0pt}\ \isaconst{gml{\isacharunderscore}{\kern0pt}ElEq}\ \isavar{{\isasymGamma}}\ \isavar{a}\ \isavar{a{\isacharprime}{\kern0pt}}\ \isavar{A}{\isacharsemicolon}{\kern0pt}\ \isaconst{gml{\isacharunderscore}{\kern0pt}ElEq}\ \isavar{{\isasymGamma}}\ \isavar{b}\ \isavar{b{\isacharprime}{\kern0pt}}\ \isavar{A}{\isasymrbrakk}\ {\isasymLongrightarrow}\ \isaconst{gml{\isacharunderscore}{\kern0pt}TyEq}\ \isavar{{\isasymGamma}}\ {\isacharparenleft}{\kern0pt}\isafree{jId}\ \isavar{A}\ \isavar{a}\ \isavar{b}{\isacharparenright}{\kern0pt}\ {\isacharparenleft}{\kern0pt}\isafree{jId}\ \isavar{A{\isacharprime}{\kern0pt}}\ \isavar{a{\isacharprime}{\kern0pt}}\ \isavar{b{\isacharprime}{\kern0pt}}{\isacharparenright}{\kern0pt}\isasep\isanewline%
}%
\SNIP{Hybrids-Paper-Statements:thm:gml-s-id-rules-3}{%
\isaconst{gml{\isacharunderscore}{\kern0pt}El}\ \isavar{{\isasymGamma}}\ \isavar{a}\ \isavar{A}\ {\isasymLongrightarrow}\ \isaconst{gml{\isacharunderscore}{\kern0pt}El}\ \isavar{{\isasymGamma}}\ \isafree{jRefl}\ {\isacharparenleft}{\kern0pt}\isafree{jId}\ \isavar{A}\ \isavar{a}\ \isavar{a}{\isacharparenright}{\kern0pt}\isasep\isanewline%
}%
\SNIP{Hybrids-Paper-Statements:thm:gml-s-id-rules-4}{%
{\isasymlbrakk}\isaconst{gml{\isacharunderscore}{\kern0pt}El}\ \isavar{{\isasymGamma}}\ \isavar{c}\ {\isacharparenleft}{\kern0pt}\isafree{jId}\ \isavar{A}\ \isavar{a}\ \isavar{b}{\isacharparenright}{\kern0pt}{\isacharsemicolon}{\kern0pt}\ \isaconst{gml{\isacharunderscore}{\kern0pt}El}\ \isavar{{\isasymGamma}}\ \isavar{a}\ \isavar{A}{\isacharsemicolon}{\kern0pt}\ \isaconst{gml{\isacharunderscore}{\kern0pt}El}\ \isavar{{\isasymGamma}}\ \isavar{b}\ \isavar{A}{\isasymrbrakk}\ {\isasymLongrightarrow}\ \isaconst{gml{\isacharunderscore}{\kern0pt}ElEq}\ \isavar{{\isasymGamma}}\ \isavar{a}\ \isavar{b}\ \isavar{A}\isasep\isanewline%
}%
\SNIP{Hybrids-Paper-Statements:thm:gml-s-id-rules-5}{%
{\isasymlbrakk}\isaconst{gml{\isacharunderscore}{\kern0pt}El}\ \isavar{{\isasymGamma}}\ \isavar{c}\ {\isacharparenleft}{\kern0pt}\isafree{jId}\ \isavar{A}\ \isavar{a}\ \isavar{b}{\isacharparenright}{\kern0pt}{\isacharsemicolon}{\kern0pt}\ \isaconst{gml{\isacharunderscore}{\kern0pt}El}\ \isavar{{\isasymGamma}}\ \isavar{a}\ \isavar{A}{\isacharsemicolon}{\kern0pt}\ \isaconst{gml{\isacharunderscore}{\kern0pt}El}\ \isavar{{\isasymGamma}}\ \isavar{b}\ \isavar{A}{\isasymrbrakk}\ {\isasymLongrightarrow}\ \isaconst{gml{\isacharunderscore}{\kern0pt}ElEq}\ \isavar{{\isasymGamma}}\ \isavar{c}\ \isafree{jRefl}\ {\isacharparenleft}{\kern0pt}\isafree{jId}\ \isavar{A}\ \isavar{a}\ \isavar{b}{\isacharparenright}{\kern0pt}}%
}%
\SNIP{Hybrids-Paper-Statements:context:gml-jnat-0}{%
\isakeywordONE{context}\isamarkupfalse%
\ gml{\isacharunderscore}{\kern0pt}jnat%
}%
\SNIP{Hybrids-Paper-Statements:thm:gml-s-nat-rules-0}{%
\isakeywordONE{thm}\isamarkupfalse%
\ gml{\isacharunderscore}{\kern0pt}s{\isacharunderscore}{\kern0pt}nat{\isacharunderscore}{\kern0pt}rules%
\isanewline%
}%
\SNIP{Hybrids-Paper-Statements:thm:gml-s-nat-rules-1}{%
\isa{\isaconst{gml{\isacharunderscore}{\kern0pt}Ty}\ \isavar{{\isasymGamma}}\ \isafree{jNat}\isasep\isanewline%
}%
\SNIP{Hybrids-Paper-Statements:thm:gml-s-nat-rules-2}{%
\isaconst{gml{\isacharunderscore}{\kern0pt}El}\ \isavar{{\isasymGamma}}\ \isafree{jZero}\ \isafree{jNat}\isasep\isanewline%
}%
\SNIP{Hybrids-Paper-Statements:thm:gml-s-nat-rules-3}{%
\isaconst{gml{\isacharunderscore}{\kern0pt}El}\ \isavar{{\isasymGamma}}\ \isavar{n}\ \isafree{jNat}\ {\isasymLongrightarrow}\ \isaconst{gml{\isacharunderscore}{\kern0pt}El}\ \isavar{{\isasymGamma}}\ {\isacharparenleft}{\kern0pt}\isafree{jSuc}\ \isavar{n}{\isacharparenright}{\kern0pt}\ \isafree{jNat}\isasep\isanewline%
}%
\SNIP{Hybrids-Paper-Statements:thm:gml-s-nat-rules-4}{%
\isaconst{gml{\isacharunderscore}{\kern0pt}ElEq}\ \isavar{{\isasymGamma}}\ \isavar{n}\ \isavar{n{\isacharprime}{\kern0pt}}\ \isafree{jNat}\ {\isasymLongrightarrow}\ \isaconst{gml{\isacharunderscore}{\kern0pt}ElEq}\ \isavar{{\isasymGamma}}\ {\isacharparenleft}{\kern0pt}\isafree{jSuc}\ \isavar{n}{\isacharparenright}{\kern0pt}\ {\isacharparenleft}{\kern0pt}\isafree{jSuc}\ \isavar{n{\isacharprime}{\kern0pt}}{\isacharparenright}{\kern0pt}\ \isafree{jNat}\isasep\isanewline%
}%
\SNIP{Hybrids-Paper-Statements:thm:gml-s-nat-rules-5}{%
{\isasymlbrakk}\isaconst{gml{\isacharunderscore}{\kern0pt}Ty}\ {\isacharparenleft}{\kern0pt}\isafree{jNat}\ {\isacharhash}{\kern0pt}\ \isavar{{\isasymGamma}}{\isacharparenright}{\kern0pt}\ \isavar{C}{\isacharsemicolon}{\kern0pt}\ \isaconst{gml{\isacharunderscore}{\kern0pt}El}\ \isavar{{\isasymGamma}}\ \isavar{z}\ {\isacharparenleft}{\kern0pt}\isafree{jiT}\ \isafree{jZero}\ \isavar{C}{\isacharparenright}{\kern0pt}{\isacharsemicolon}{\kern0pt}\ \isaconst{gml{\isacharunderscore}{\kern0pt}El}\ {\isacharparenleft}{\kern0pt}\isavar{C}\ {\isacharhash}{\kern0pt}\ \isafree{jNat}\ {\isacharhash}{\kern0pt}\ \isavar{{\isasymGamma}}{\isacharparenright}{\kern0pt}\ \isavar{s}\ {\isacharparenleft}{\kern0pt}\isafree{jmSuc}\ \isavar{C}{\isacharparenright}{\kern0pt}{\isacharsemicolon}{\kern0pt}\ \isaconst{gml{\isacharunderscore}{\kern0pt}El}\ \isavar{{\isasymGamma}}\ \isavar{n}\ \isafree{jNat}{\isasymrbrakk}\ {\isasymLongrightarrow}\ \isaconst{gml{\isacharunderscore}{\kern0pt}El}\ \isavar{{\isasymGamma}}\ {\isacharparenleft}{\kern0pt}\isafree{jRec}\ \isavar{C}\ \isavar{z}\ \isavar{s}\ \isavar{n}{\isacharparenright}{\kern0pt}\ {\isacharparenleft}{\kern0pt}\isafree{jiT}\ \isavar{n}\ \isavar{C}{\isacharparenright}{\kern0pt}\isasep\isanewline%
}%
\SNIP{Hybrids-Paper-Statements:thm:gml-s-nat-rules-6}{%
{\isasymlbrakk}\isaconst{gml{\isacharunderscore}{\kern0pt}Ty}\ {\isacharparenleft}{\kern0pt}\isafree{jNat}\ {\isacharhash}{\kern0pt}\ \isavar{{\isasymGamma}}{\isacharparenright}{\kern0pt}\ \isavar{C}{\isacharsemicolon}{\kern0pt}\ \isaconst{gml{\isacharunderscore}{\kern0pt}TyEq}\ {\isacharparenleft}{\kern0pt}\isafree{jNat}\ {\isacharhash}{\kern0pt}\ \isavar{{\isasymGamma}}{\isacharparenright}{\kern0pt}\ \isavar{C}\ \isavar{C{\isacharprime}{\kern0pt}}{\isacharsemicolon}{\kern0pt}\ \isaconst{gml{\isacharunderscore}{\kern0pt}ElEq}\ \isavar{{\isasymGamma}}\ \isavar{z}\ \isavar{z{\isacharprime}{\kern0pt}}\ {\isacharparenleft}{\kern0pt}\isafree{jiT}\ \isafree{jZero}\ \isavar{C}{\isacharparenright}{\kern0pt}{\isacharsemicolon}{\kern0pt}\ \isaconst{gml{\isacharunderscore}{\kern0pt}ElEq}\ {\isacharparenleft}{\kern0pt}\isavar{C}\ {\isacharhash}{\kern0pt}\ \isafree{jNat}\ {\isacharhash}{\kern0pt}\ \isavar{{\isasymGamma}}{\isacharparenright}{\kern0pt}\ \isavar{s}\ \isavar{s{\isacharprime}{\kern0pt}}\ {\isacharparenleft}{\kern0pt}\isafree{jmSuc}\ \isavar{C}{\isacharparenright}{\kern0pt}{\isacharsemicolon}{\kern0pt}\ \isaconst{gml{\isacharunderscore}{\kern0pt}ElEq}\ \isavar{{\isasymGamma}}\ \isavar{n}\ \isavar{n{\isacharprime}{\kern0pt}}\ \isafree{jNat}{\isasymrbrakk}\ {\isasymLongrightarrow}\ \isaconst{gml{\isacharunderscore}{\kern0pt}ElEq}\ \isavar{{\isasymGamma}}\ {\isacharparenleft}{\kern0pt}\isafree{jRec}\ \isavar{C}\ \isavar{z}\ \isavar{s}\ \isavar{n}{\isacharparenright}{\kern0pt}\ {\isacharparenleft}{\kern0pt}\isafree{jRec}\ \isavar{C{\isacharprime}{\kern0pt}}\ \isavar{z{\isacharprime}{\kern0pt}}\ \isavar{s{\isacharprime}{\kern0pt}}\ \isavar{n{\isacharprime}{\kern0pt}}{\isacharparenright}{\kern0pt}\ {\isacharparenleft}{\kern0pt}\isafree{jiT}\ \isavar{n}\ \isavar{C}{\isacharparenright}{\kern0pt}\isasep\isanewline%
}%
\SNIP{Hybrids-Paper-Statements:thm:gml-s-nat-rules-7}{%
{\isasymlbrakk}\isaconst{gml{\isacharunderscore}{\kern0pt}Ty}\ {\isacharparenleft}{\kern0pt}\isafree{jNat}\ {\isacharhash}{\kern0pt}\ \isavar{{\isasymGamma}}{\isacharparenright}{\kern0pt}\ \isavar{C}{\isacharsemicolon}{\kern0pt}\ \isaconst{gml{\isacharunderscore}{\kern0pt}El}\ \isavar{{\isasymGamma}}\ \isavar{z}\ {\isacharparenleft}{\kern0pt}\isafree{jiT}\ \isafree{jZero}\ \isavar{C}{\isacharparenright}{\kern0pt}{\isacharsemicolon}{\kern0pt}\ \isaconst{gml{\isacharunderscore}{\kern0pt}El}\ {\isacharparenleft}{\kern0pt}\isavar{C}\ {\isacharhash}{\kern0pt}\ \isafree{jNat}\ {\isacharhash}{\kern0pt}\ \isavar{{\isasymGamma}}{\isacharparenright}{\kern0pt}\ \isavar{s}\ {\isacharparenleft}{\kern0pt}\isafree{jmSuc}\ \isavar{C}{\isacharparenright}{\kern0pt}{\isasymrbrakk}\ {\isasymLongrightarrow}\ \isaconst{gml{\isacharunderscore}{\kern0pt}ElEq}\ \isavar{{\isasymGamma}}\ {\isacharparenleft}{\kern0pt}\isafree{jRec}\ \isavar{C}\ \isavar{z}\ \isavar{s}\ \isafree{jZero}{\isacharparenright}{\kern0pt}\ \isavar{z}\ {\isacharparenleft}{\kern0pt}\isafree{jiT}\ \isafree{jZero}\ \isavar{C}{\isacharparenright}{\kern0pt}\isasep\isanewline%
}%
\SNIP{Hybrids-Paper-Statements:thm:gml-s-nat-rules-8}{%
{\isasymlbrakk}\isaconst{gml{\isacharunderscore}{\kern0pt}Ty}\ {\isacharparenleft}{\kern0pt}\isafree{jNat}\ {\isacharhash}{\kern0pt}\ \isavar{{\isasymGamma}}{\isacharparenright}{\kern0pt}\ \isavar{C}{\isacharsemicolon}{\kern0pt}\ \isaconst{gml{\isacharunderscore}{\kern0pt}El}\ \isavar{{\isasymGamma}}\ \isavar{z}\ {\isacharparenleft}{\kern0pt}\isafree{jiT}\ \isafree{jZero}\ \isavar{C}{\isacharparenright}{\kern0pt}{\isacharsemicolon}{\kern0pt}\ \isaconst{gml{\isacharunderscore}{\kern0pt}El}\ {\isacharparenleft}{\kern0pt}\isavar{C}\ {\isacharhash}{\kern0pt}\ \isafree{jNat}\ {\isacharhash}{\kern0pt}\ \isavar{{\isasymGamma}}{\isacharparenright}{\kern0pt}\ \isavar{s}\ {\isacharparenleft}{\kern0pt}\isafree{jmSuc}\ \isavar{C}{\isacharparenright}{\kern0pt}{\isacharsemicolon}{\kern0pt}\ \isaconst{gml{\isacharunderscore}{\kern0pt}El}\ \isavar{{\isasymGamma}}\ \isavar{n}\ \isafree{jNat}{\isasymrbrakk}\ {\isasymLongrightarrow}\ \isaconst{gml{\isacharunderscore}{\kern0pt}ElEq}\ \isavar{{\isasymGamma}}\ {\isacharparenleft}{\kern0pt}\isafree{jRec}\ \isavar{C}\ \isavar{z}\ \isavar{s}\ {\isacharparenleft}{\kern0pt}\isafree{jSuc}\ \isavar{n}{\isacharparenright}{\kern0pt}{\isacharparenright}{\kern0pt}\ {\isacharparenleft}{\kern0pt}\isafree{ji{\isadigit{2}}O}\ \isavar{n}\ {\isacharparenleft}{\kern0pt}\isafree{jRec}\ \isavar{C}\ \isavar{z}\ \isavar{s}\ \isavar{n}{\isacharparenright}{\kern0pt}\ \isavar{s}{\isacharparenright}{\kern0pt}\ {\isacharparenleft}{\kern0pt}\isafree{jiT}\ {\isacharparenleft}{\kern0pt}\isafree{jSuc}\ \isavar{n}{\isacharparenright}{\kern0pt}\ \isavar{C}{\isacharparenright}{\kern0pt}}%
}%
\SNIP{Hybrids-Paper-Statements:context:gml-jpi-0}{%
\isakeywordONE{context}\isamarkupfalse%
\ gml{\isacharunderscore}{\kern0pt}jpi%
}%
\SNIP{Hybrids-Paper-Statements:thm:gml-s-pi-rules-0}{%
\isakeywordONE{thm}\isamarkupfalse%
\ gml{\isacharunderscore}{\kern0pt}s{\isacharunderscore}{\kern0pt}pi{\isacharunderscore}{\kern0pt}rules%
\isanewline%
}%
\SNIP{Hybrids-Paper-Statements:thm:gml-s-pi-rules-1}{%
\isa{{\isasymlbrakk}\isaconst{gml{\isacharunderscore}{\kern0pt}Ty}\ \isavar{{\isasymGamma}}\ \isavar{A}{\isacharsemicolon}{\kern0pt}\ \isaconst{gml{\isacharunderscore}{\kern0pt}Ty}\ {\isacharparenleft}{\kern0pt}\isavar{A}\ {\isacharhash}{\kern0pt}\ \isavar{{\isasymGamma}}{\isacharparenright}{\kern0pt}\ \isavar{B}{\isasymrbrakk}\ {\isasymLongrightarrow}\ \isaconst{gml{\isacharunderscore}{\kern0pt}Ty}\ \isavar{{\isasymGamma}}\ {\isacharparenleft}{\kern0pt}\isafree{jPi}\ \isavar{A}\ \isavar{B}{\isacharparenright}{\kern0pt}\isasep\isanewline%
}%
\SNIP{Hybrids-Paper-Statements:thm:gml-s-pi-rules-2}{%
{\isasymlbrakk}\isaconst{gml{\isacharunderscore}{\kern0pt}Ty}\ \isavar{{\isasymGamma}}\ \isavar{A}{\isacharsemicolon}{\kern0pt}\ \isaconst{gml{\isacharunderscore}{\kern0pt}El}\ {\isacharparenleft}{\kern0pt}\isavar{A}\ {\isacharhash}{\kern0pt}\ \isavar{{\isasymGamma}}{\isacharparenright}{\kern0pt}\ \isavar{b}\ \isavar{B}{\isasymrbrakk}\ {\isasymLongrightarrow}\ \isaconst{gml{\isacharunderscore}{\kern0pt}El}\ \isavar{{\isasymGamma}}\ {\isacharparenleft}{\kern0pt}\isafree{jLam}\ \isavar{A}\ \isavar{b}{\isacharparenright}{\kern0pt}\ {\isacharparenleft}{\kern0pt}\isafree{jPi}\ \isavar{A}\ \isavar{B}{\isacharparenright}{\kern0pt}\isasep\isanewline%
}%
\SNIP{Hybrids-Paper-Statements:thm:gml-s-pi-rules-3}{%
{\isasymlbrakk}\isaconst{gml{\isacharunderscore}{\kern0pt}Ty}\ {\isacharparenleft}{\kern0pt}\isavar{A}\ {\isacharhash}{\kern0pt}\ \isavar{{\isasymGamma}}{\isacharparenright}{\kern0pt}\ \isavar{B}{\isacharsemicolon}{\kern0pt}\ \isaconst{gml{\isacharunderscore}{\kern0pt}El}\ \isavar{{\isasymGamma}}\ \isavar{f}\ {\isacharparenleft}{\kern0pt}\isafree{jPi}\ \isavar{A}\ \isavar{B}{\isacharparenright}{\kern0pt}{\isacharsemicolon}{\kern0pt}\ \isaconst{gml{\isacharunderscore}{\kern0pt}El}\ \isavar{{\isasymGamma}}\ \isavar{a}\ \isavar{A}{\isasymrbrakk}\ {\isasymLongrightarrow}\ \isaconst{gml{\isacharunderscore}{\kern0pt}El}\ \isavar{{\isasymGamma}}\ {\isacharparenleft}{\kern0pt}\isafree{jApp}\ \isavar{f}\ \isavar{a}{\isacharparenright}{\kern0pt}\ {\isacharparenleft}{\kern0pt}\isafree{jiT}\ \isavar{a}\ \isavar{B}{\isacharparenright}{\kern0pt}\isasep\isanewline%
}%
\SNIP{Hybrids-Paper-Statements:thm:gml-s-pi-rules-4}{%
{\isasymlbrakk}\isaconst{gml{\isacharunderscore}{\kern0pt}Ty}\ {\isacharparenleft}{\kern0pt}\isavar{A}\ {\isacharhash}{\kern0pt}\ \isavar{{\isasymGamma}}{\isacharparenright}{\kern0pt}\ \isavar{B}{\isacharsemicolon}{\kern0pt}\ \isaconst{gml{\isacharunderscore}{\kern0pt}El}\ {\isacharparenleft}{\kern0pt}\isavar{A}\ {\isacharhash}{\kern0pt}\ \isavar{{\isasymGamma}}{\isacharparenright}{\kern0pt}\ \isavar{b}\ \isavar{B}{\isacharsemicolon}{\kern0pt}\ \isaconst{gml{\isacharunderscore}{\kern0pt}El}\ \isavar{{\isasymGamma}}\ \isavar{a}\ \isavar{A}{\isasymrbrakk}\ {\isasymLongrightarrow}\ \isaconst{gml{\isacharunderscore}{\kern0pt}ElEq}\ \isavar{{\isasymGamma}}\ {\isacharparenleft}{\kern0pt}\isafree{jApp}\ {\isacharparenleft}{\kern0pt}\isafree{jLam}\ \isavar{A}\ \isavar{b}{\isacharparenright}{\kern0pt}\ \isavar{a}{\isacharparenright}{\kern0pt}\ {\isacharparenleft}{\kern0pt}\isafree{jiO}\ \isavar{a}\ \isavar{b}{\isacharparenright}{\kern0pt}\ {\isacharparenleft}{\kern0pt}\isafree{jiT}\ \isavar{a}\ \isavar{B}{\isacharparenright}{\kern0pt}\isasep\isanewline%
}%
\SNIP{Hybrids-Paper-Statements:thm:gml-s-pi-rules-5}{%
{\isasymlbrakk}\isaconst{gml{\isacharunderscore}{\kern0pt}TyEq}\ \isavar{{\isasymGamma}}\ \isavar{A}\ \isavar{A{\isacharprime}{\kern0pt}}{\isacharsemicolon}{\kern0pt}\ \isaconst{gml{\isacharunderscore}{\kern0pt}TyEq}\ {\isacharparenleft}{\kern0pt}\isavar{A}\ {\isacharhash}{\kern0pt}\ \isavar{{\isasymGamma}}{\isacharparenright}{\kern0pt}\ \isavar{B}\ \isavar{B{\isacharprime}{\kern0pt}}{\isasymrbrakk}\ {\isasymLongrightarrow}\ \isaconst{gml{\isacharunderscore}{\kern0pt}TyEq}\ \isavar{{\isasymGamma}}\ {\isacharparenleft}{\kern0pt}\isafree{jPi}\ \isavar{A}\ \isavar{B}{\isacharparenright}{\kern0pt}\ {\isacharparenleft}{\kern0pt}\isafree{jPi}\ \isavar{A{\isacharprime}{\kern0pt}}\ \isavar{B{\isacharprime}{\kern0pt}}{\isacharparenright}{\kern0pt}\isasep\isanewline%
}%
\SNIP{Hybrids-Paper-Statements:thm:gml-s-pi-rules-6}{%
{\isasymlbrakk}\isaconst{gml{\isacharunderscore}{\kern0pt}Ty}\ \isavar{{\isasymGamma}}\ \isavar{A}{\isacharsemicolon}{\kern0pt}\ \isaconst{gml{\isacharunderscore}{\kern0pt}ElEq}\ {\isacharparenleft}{\kern0pt}\isavar{A}\ {\isacharhash}{\kern0pt}\ \isavar{{\isasymGamma}}{\isacharparenright}{\kern0pt}\ \isavar{b}\ \isavar{b{\isacharprime}{\kern0pt}}\ \isavar{B}{\isasymrbrakk}\ {\isasymLongrightarrow}\ \isaconst{gml{\isacharunderscore}{\kern0pt}ElEq}\ \isavar{{\isasymGamma}}\ {\isacharparenleft}{\kern0pt}\isafree{jLam}\ \isavar{A}\ \isavar{b}{\isacharparenright}{\kern0pt}\ {\isacharparenleft}{\kern0pt}\isafree{jLam}\ \isavar{A}\ \isavar{b{\isacharprime}{\kern0pt}}{\isacharparenright}{\kern0pt}\ {\isacharparenleft}{\kern0pt}\isafree{jPi}\ \isavar{A}\ \isavar{B}{\isacharparenright}{\kern0pt}\isasep\isanewline%
}%
\SNIP{Hybrids-Paper-Statements:thm:gml-s-pi-rules-7}{%
{\isasymlbrakk}\isaconst{gml{\isacharunderscore}{\kern0pt}Ty}\ \isavar{{\isasymGamma}}\ \isavar{A}{\isacharsemicolon}{\kern0pt}\ \isaconst{gml{\isacharunderscore}{\kern0pt}Ty}\ {\isacharparenleft}{\kern0pt}\isavar{A}\ {\isacharhash}{\kern0pt}\ \isavar{{\isasymGamma}}{\isacharparenright}{\kern0pt}\ \isavar{B}{\isacharsemicolon}{\kern0pt}\ \isaconst{gml{\isacharunderscore}{\kern0pt}El}\ \isavar{{\isasymGamma}}\ \isavar{f}\ {\isacharparenleft}{\kern0pt}\isafree{jPi}\ \isavar{A}\ \isavar{B}{\isacharparenright}{\kern0pt}{\isasymrbrakk}\ {\isasymLongrightarrow}\ \isaconst{gml{\isacharunderscore}{\kern0pt}ElEq}\ \isavar{{\isasymGamma}}\ {\isacharparenleft}{\kern0pt}\isafree{jLam}\ \isavar{A}\ {\isacharparenleft}{\kern0pt}\isafree{jApp}\ {\isacharparenleft}{\kern0pt}\isafree{jlO}\ \isavar{f}{\isacharparenright}{\kern0pt}\ {\isacharparenleft}{\kern0pt}\isafree{jV}\ {\isadigit{0}}{\isacharparenright}{\kern0pt}{\isacharparenright}{\kern0pt}{\isacharparenright}{\kern0pt}\ \isavar{f}\ {\isacharparenleft}{\kern0pt}\isafree{jPi}\ \isavar{A}\ \isavar{B}{\isacharparenright}{\kern0pt}\isasep\isanewline%
}%
\SNIP{Hybrids-Paper-Statements:thm:gml-s-pi-rules-8}{%
{\isasymlbrakk}\isaconst{gml{\isacharunderscore}{\kern0pt}Ty}\ {\isacharparenleft}{\kern0pt}\isavar{A}\ {\isacharhash}{\kern0pt}\ \isavar{{\isasymGamma}}{\isacharparenright}{\kern0pt}\ \isavar{B}{\isacharsemicolon}{\kern0pt}\ \isaconst{gml{\isacharunderscore}{\kern0pt}ElEq}\ \isavar{{\isasymGamma}}\ \isavar{f}\ \isavar{f{\isacharprime}{\kern0pt}}\ {\isacharparenleft}{\kern0pt}\isafree{jPi}\ \isavar{A}\ \isavar{B}{\isacharparenright}{\kern0pt}{\isacharsemicolon}{\kern0pt}\ \isaconst{gml{\isacharunderscore}{\kern0pt}ElEq}\ \isavar{{\isasymGamma}}\ \isavar{a}\ \isavar{a{\isacharprime}{\kern0pt}}\ \isavar{A}{\isasymrbrakk}\ {\isasymLongrightarrow}\ \isaconst{gml{\isacharunderscore}{\kern0pt}ElEq}\ \isavar{{\isasymGamma}}\ {\isacharparenleft}{\kern0pt}\isafree{jApp}\ \isavar{f}\ \isavar{a}{\isacharparenright}{\kern0pt}\ {\isacharparenleft}{\kern0pt}\isafree{jApp}\ \isavar{f{\isacharprime}{\kern0pt}}\ \isavar{a{\isacharprime}{\kern0pt}}{\isacharparenright}{\kern0pt}\ {\isacharparenleft}{\kern0pt}\isafree{jiT}\ \isavar{a}\ \isavar{B}{\isacharparenright}{\kern0pt}}%
}%
\SNIP{Hybrids-Paper-Statements:thm:gml-s-appE-0}{%
\isakeywordONE{thm}\isamarkupfalse%
\ gml{\isacharunderscore}{\kern0pt}s{\isacharunderscore}{\kern0pt}appE%
\isanewline%
}%
\SNIP{Hybrids-Paper-Statements:thm:gml-s-appE-1}{%
\isa{{\isasymlbrakk}\isaconst{gml{\isacharunderscore}{\kern0pt}Ty}\ {\isacharparenleft}{\kern0pt}\isavar{A}\ {\isacharhash}{\kern0pt}\ \isavar{{\isasymGamma}}{\isacharparenright}{\kern0pt}\ \isavar{B}{\isacharsemicolon}{\kern0pt}\ \isaconst{gml{\isacharunderscore}{\kern0pt}El}\ \isavar{{\isasymGamma}}\ \isavar{f}\ {\isacharparenleft}{\kern0pt}\isafree{jPi}\ \isavar{A}\ \isavar{B}{\isacharparenright}{\kern0pt}{\isacharsemicolon}{\kern0pt}\ \isaconst{gml{\isacharunderscore}{\kern0pt}El}\ \isavar{{\isasymGamma}}\ \isavar{a}\ \isavar{A}{\isasymrbrakk}\ {\isasymLongrightarrow}\ \isaconst{gml{\isacharunderscore}{\kern0pt}El}\ \isavar{{\isasymGamma}}\ {\isacharparenleft}{\kern0pt}\isafree{jApp}\ \isavar{f}\ \isavar{a}{\isacharparenright}{\kern0pt}\ {\isacharparenleft}{\kern0pt}\isafree{jiT}\ \isavar{a}\ \isavar{B}{\isacharparenright}{\kern0pt}}%
}%
\SNIP{Hybrids-Paper-Statements:context:gml-jpl-0}{%
\isakeywordONE{context}\isamarkupfalse%
\ gml{\isacharunderscore}{\kern0pt}jpl%
}%
\SNIP{Hybrids-Paper-Statements:thm:gml-s-pl-rules-0}{%
\isakeywordONE{thm}\isamarkupfalse%
\ gml{\isacharunderscore}{\kern0pt}s{\isacharunderscore}{\kern0pt}pl{\isacharunderscore}{\kern0pt}rules%
\isanewline%
}%
\SNIP{Hybrids-Paper-Statements:thm:gml-s-pl-rules-1}{%
\isa{{\isasymlbrakk}\isaconst{gml{\isacharunderscore}{\kern0pt}Ty}\ \isavar{{\isasymGamma}}\ \isavar{A}{\isacharsemicolon}{\kern0pt}\ \isaconst{gml{\isacharunderscore}{\kern0pt}Ty}\ \isavar{{\isasymGamma}}\ \isavar{B}{\isasymrbrakk}\ {\isasymLongrightarrow}\ \isaconst{gml{\isacharunderscore}{\kern0pt}Ty}\ \isavar{{\isasymGamma}}\ {\isacharparenleft}{\kern0pt}\isafree{jPlus}\ \isavar{A}\ \isavar{B}{\isacharparenright}{\kern0pt}\isasep\isanewline%
}%
\SNIP{Hybrids-Paper-Statements:thm:gml-s-pl-rules-2}{%
{\isasymlbrakk}\isaconst{gml{\isacharunderscore}{\kern0pt}TyEq}\ \isavar{{\isasymGamma}}\ \isavar{A}\ \isavar{A{\isacharprime}{\kern0pt}}{\isacharsemicolon}{\kern0pt}\ \isaconst{gml{\isacharunderscore}{\kern0pt}TyEq}\ \isavar{{\isasymGamma}}\ \isavar{B}\ \isavar{B{\isacharprime}{\kern0pt}}{\isasymrbrakk}\ {\isasymLongrightarrow}\ \isaconst{gml{\isacharunderscore}{\kern0pt}TyEq}\ \isavar{{\isasymGamma}}\ {\isacharparenleft}{\kern0pt}\isafree{jPlus}\ \isavar{A}\ \isavar{B}{\isacharparenright}{\kern0pt}\ {\isacharparenleft}{\kern0pt}\isafree{jPlus}\ \isavar{A{\isacharprime}{\kern0pt}}\ \isavar{B{\isacharprime}{\kern0pt}}{\isacharparenright}{\kern0pt}\isasep\isanewline%
}%
\SNIP{Hybrids-Paper-Statements:thm:gml-s-pl-rules-3}{%
{\isasymlbrakk}\isaconst{gml{\isacharunderscore}{\kern0pt}Ty}\ \isavar{{\isasymGamma}}\ \isavar{B}{\isacharsemicolon}{\kern0pt}\ \isaconst{gml{\isacharunderscore}{\kern0pt}El}\ \isavar{{\isasymGamma}}\ \isavar{a}\ \isavar{A}{\isasymrbrakk}\ {\isasymLongrightarrow}\ \isaconst{gml{\isacharunderscore}{\kern0pt}El}\ \isavar{{\isasymGamma}}\ {\isacharparenleft}{\kern0pt}\isafree{jInl}\ \isavar{a}{\isacharparenright}{\kern0pt}\ {\isacharparenleft}{\kern0pt}\isafree{jPlus}\ \isavar{A}\ \isavar{B}{\isacharparenright}{\kern0pt}\isasep\isanewline%
}%
\SNIP{Hybrids-Paper-Statements:thm:gml-s-pl-rules-4}{%
{\isasymlbrakk}\isaconst{gml{\isacharunderscore}{\kern0pt}Ty}\ \isavar{{\isasymGamma}}\ \isavar{A}{\isacharsemicolon}{\kern0pt}\ \isaconst{gml{\isacharunderscore}{\kern0pt}El}\ \isavar{{\isasymGamma}}\ \isavar{b}\ \isavar{B}{\isasymrbrakk}\ {\isasymLongrightarrow}\ \isaconst{gml{\isacharunderscore}{\kern0pt}El}\ \isavar{{\isasymGamma}}\ {\isacharparenleft}{\kern0pt}\isafree{jInr}\ \isavar{b}{\isacharparenright}{\kern0pt}\ {\isacharparenleft}{\kern0pt}\isafree{jPlus}\ \isavar{A}\ \isavar{B}{\isacharparenright}{\kern0pt}\isasep\isanewline%
}%
\SNIP{Hybrids-Paper-Statements:thm:gml-s-pl-rules-5}{%
{\isasymlbrakk}\isaconst{gml{\isacharunderscore}{\kern0pt}Ty}\ \isavar{{\isasymGamma}}\ \isavar{B}{\isacharsemicolon}{\kern0pt}\ \isaconst{gml{\isacharunderscore}{\kern0pt}ElEq}\ \isavar{{\isasymGamma}}\ \isavar{a}\ \isavar{a{\isacharprime}{\kern0pt}}\ \isavar{A}{\isasymrbrakk}\ {\isasymLongrightarrow}\ \isaconst{gml{\isacharunderscore}{\kern0pt}ElEq}\ \isavar{{\isasymGamma}}\ {\isacharparenleft}{\kern0pt}\isafree{jInl}\ \isavar{a}{\isacharparenright}{\kern0pt}\ {\isacharparenleft}{\kern0pt}\isafree{jInl}\ \isavar{a{\isacharprime}{\kern0pt}}{\isacharparenright}{\kern0pt}\ {\isacharparenleft}{\kern0pt}\isafree{jPlus}\ \isavar{A}\ \isavar{B}{\isacharparenright}{\kern0pt}\isasep\isanewline%
}%
\SNIP{Hybrids-Paper-Statements:thm:gml-s-pl-rules-6}{%
{\isasymlbrakk}\isaconst{gml{\isacharunderscore}{\kern0pt}Ty}\ \isavar{{\isasymGamma}}\ \isavar{A}{\isacharsemicolon}{\kern0pt}\ \isaconst{gml{\isacharunderscore}{\kern0pt}ElEq}\ \isavar{{\isasymGamma}}\ \isavar{b}\ \isavar{b{\isacharprime}{\kern0pt}}\ \isavar{B}{\isasymrbrakk}\ {\isasymLongrightarrow}\ \isaconst{gml{\isacharunderscore}{\kern0pt}ElEq}\ \isavar{{\isasymGamma}}\ {\isacharparenleft}{\kern0pt}\isafree{jInr}\ \isavar{b}{\isacharparenright}{\kern0pt}\ {\isacharparenleft}{\kern0pt}\isafree{jInr}\ \isavar{b{\isacharprime}{\kern0pt}}{\isacharparenright}{\kern0pt}\ {\isacharparenleft}{\kern0pt}\isafree{jPlus}\ \isavar{A}\ \isavar{B}{\isacharparenright}{\kern0pt}\isasep\isanewline%
}%
\SNIP{Hybrids-Paper-Statements:thm:gml-s-pl-rules-7}{%
{\isasymlbrakk}\isaconst{gml{\isacharunderscore}{\kern0pt}Ty}\ \isavar{{\isasymGamma}}\ \isavar{A}{\isacharsemicolon}{\kern0pt}\ \isaconst{gml{\isacharunderscore}{\kern0pt}Ty}\ \isavar{{\isasymGamma}}\ \isavar{B}{\isacharsemicolon}{\kern0pt}\ \isaconst{gml{\isacharunderscore}{\kern0pt}Ty}\ {\isacharparenleft}{\kern0pt}\isafree{jPlus}\ \isavar{A}\ \isavar{B}\ {\isacharhash}{\kern0pt}\ \isavar{{\isasymGamma}}{\isacharparenright}{\kern0pt}\ \isavar{C}{\isacharsemicolon}{\kern0pt}\ \isaconst{gml{\isacharunderscore}{\kern0pt}El}\ {\isacharparenleft}{\kern0pt}\isavar{A}\ {\isacharhash}{\kern0pt}\ \isavar{{\isasymGamma}}{\isacharparenright}{\kern0pt}\ \isavar{d}\ {\isacharparenleft}{\kern0pt}\isafree{jmInl}\ \isavar{C}{\isacharparenright}{\kern0pt}{\isacharsemicolon}{\kern0pt}\ \isaconst{gml{\isacharunderscore}{\kern0pt}El}\ {\isacharparenleft}{\kern0pt}\isavar{B}\ {\isacharhash}{\kern0pt}\ \isavar{{\isasymGamma}}{\isacharparenright}{\kern0pt}\ \isavar{e}\ {\isacharparenleft}{\kern0pt}\isafree{jmInr}\ \isavar{C}{\isacharparenright}{\kern0pt}{\isacharsemicolon}{\kern0pt}\ \isaconst{gml{\isacharunderscore}{\kern0pt}El}\ \isavar{{\isasymGamma}}\ \isavar{c}\ {\isacharparenleft}{\kern0pt}\isafree{jPlus}\ \isavar{A}\ \isavar{B}{\isacharparenright}{\kern0pt}{\isasymrbrakk}\ {\isasymLongrightarrow}\ \isaconst{gml{\isacharunderscore}{\kern0pt}El}\ \isavar{{\isasymGamma}}\ {\isacharparenleft}{\kern0pt}\isafree{jCase}\ \isavar{C}\ \isavar{d}\ \isavar{e}\ \isavar{c}{\isacharparenright}{\kern0pt}\ {\isacharparenleft}{\kern0pt}\isafree{jiT}\ \isavar{c}\ \isavar{C}{\isacharparenright}{\kern0pt}\isasep\isanewline%
}%
\SNIP{Hybrids-Paper-Statements:thm:gml-s-pl-rules-8}{%
{\isasymlbrakk}\isaconst{gml{\isacharunderscore}{\kern0pt}Ty}\ \isavar{{\isasymGamma}}\ \isavar{A}{\isacharsemicolon}{\kern0pt}\ \isaconst{gml{\isacharunderscore}{\kern0pt}Ty}\ \isavar{{\isasymGamma}}\ \isavar{B}{\isacharsemicolon}{\kern0pt}\ \isaconst{gml{\isacharunderscore}{\kern0pt}Ty}\ {\isacharparenleft}{\kern0pt}\isafree{jPlus}\ \isavar{A}\ \isavar{B}\ {\isacharhash}{\kern0pt}\ \isavar{{\isasymGamma}}{\isacharparenright}{\kern0pt}\ \isavar{C}{\isacharsemicolon}{\kern0pt}\ \isaconst{gml{\isacharunderscore}{\kern0pt}TyEq}\ {\isacharparenleft}{\kern0pt}\isafree{jPlus}\ \isavar{A}\ \isavar{B}\ {\isacharhash}{\kern0pt}\ \isavar{{\isasymGamma}}{\isacharparenright}{\kern0pt}\ \isavar{C}\ \isavar{C{\isacharprime}{\kern0pt}}{\isacharsemicolon}{\kern0pt}\ \isaconst{gml{\isacharunderscore}{\kern0pt}ElEq}\ {\isacharparenleft}{\kern0pt}\isavar{A}\ {\isacharhash}{\kern0pt}\ \isavar{{\isasymGamma}}{\isacharparenright}{\kern0pt}\ \isavar{d}\ \isavar{d{\isacharprime}{\kern0pt}}\ {\isacharparenleft}{\kern0pt}\isafree{jmInl}\ \isavar{C}{\isacharparenright}{\kern0pt}{\isacharsemicolon}{\kern0pt}\ \isaconst{gml{\isacharunderscore}{\kern0pt}ElEq}\ {\isacharparenleft}{\kern0pt}\isavar{B}\ {\isacharhash}{\kern0pt}\ \isavar{{\isasymGamma}}{\isacharparenright}{\kern0pt}\ \isavar{e}\ \isavar{e{\isacharprime}{\kern0pt}}\ {\isacharparenleft}{\kern0pt}\isafree{jmInr}\ \isavar{C}{\isacharparenright}{\kern0pt}{\isacharsemicolon}{\kern0pt}\ \isaconst{gml{\isacharunderscore}{\kern0pt}ElEq}\ \isavar{{\isasymGamma}}\ \isavar{c}\ \isavar{c{\isacharprime}{\kern0pt}}\ {\isacharparenleft}{\kern0pt}\isafree{jPlus}\ \isavar{A}\ \isavar{B}{\isacharparenright}{\kern0pt}{\isasymrbrakk}\ {\isasymLongrightarrow}\ \isaconst{gml{\isacharunderscore}{\kern0pt}ElEq}\ \isavar{{\isasymGamma}}\ {\isacharparenleft}{\kern0pt}\isafree{jCase}\ \isavar{C}\ \isavar{d}\ \isavar{e}\ \isavar{c}{\isacharparenright}{\kern0pt}\ {\isacharparenleft}{\kern0pt}\isafree{jCase}\ \isavar{C{\isacharprime}{\kern0pt}}\ \isavar{d{\isacharprime}{\kern0pt}}\ \isavar{e{\isacharprime}{\kern0pt}}\ \isavar{c{\isacharprime}{\kern0pt}}{\isacharparenright}{\kern0pt}\ {\isacharparenleft}{\kern0pt}\isafree{jiT}\ \isavar{c}\ \isavar{C}{\isacharparenright}{\kern0pt}\isasep\isanewline%
}%
\SNIP{Hybrids-Paper-Statements:thm:gml-s-pl-rules-9}{%
{\isasymlbrakk}\isaconst{gml{\isacharunderscore}{\kern0pt}Ty}\ \isavar{{\isasymGamma}}\ \isavar{A}{\isacharsemicolon}{\kern0pt}\ \isaconst{gml{\isacharunderscore}{\kern0pt}Ty}\ \isavar{{\isasymGamma}}\ \isavar{B}{\isacharsemicolon}{\kern0pt}\ \isaconst{gml{\isacharunderscore}{\kern0pt}Ty}\ {\isacharparenleft}{\kern0pt}\isafree{jPlus}\ \isavar{A}\ \isavar{B}\ {\isacharhash}{\kern0pt}\ \isavar{{\isasymGamma}}{\isacharparenright}{\kern0pt}\ \isavar{C}{\isacharsemicolon}{\kern0pt}\ \isaconst{gml{\isacharunderscore}{\kern0pt}El}\ {\isacharparenleft}{\kern0pt}\isavar{A}\ {\isacharhash}{\kern0pt}\ \isavar{{\isasymGamma}}{\isacharparenright}{\kern0pt}\ \isavar{d}\ {\isacharparenleft}{\kern0pt}\isafree{jmInl}\ \isavar{C}{\isacharparenright}{\kern0pt}{\isacharsemicolon}{\kern0pt}\ \isaconst{gml{\isacharunderscore}{\kern0pt}El}\ {\isacharparenleft}{\kern0pt}\isavar{B}\ {\isacharhash}{\kern0pt}\ \isavar{{\isasymGamma}}{\isacharparenright}{\kern0pt}\ \isavar{e}\ {\isacharparenleft}{\kern0pt}\isafree{jmInr}\ \isavar{C}{\isacharparenright}{\kern0pt}{\isacharsemicolon}{\kern0pt}\ \isaconst{gml{\isacharunderscore}{\kern0pt}El}\ \isavar{{\isasymGamma}}\ \isavar{a}\ \isavar{A}{\isasymrbrakk}\ {\isasymLongrightarrow}\ \isaconst{gml{\isacharunderscore}{\kern0pt}ElEq}\ \isavar{{\isasymGamma}}\ {\isacharparenleft}{\kern0pt}\isafree{jCase}\ \isavar{C}\ \isavar{d}\ \isavar{e}\ {\isacharparenleft}{\kern0pt}\isafree{jInl}\ \isavar{a}{\isacharparenright}{\kern0pt}{\isacharparenright}{\kern0pt}\ {\isacharparenleft}{\kern0pt}\isafree{jiO}\ \isavar{a}\ \isavar{d}{\isacharparenright}{\kern0pt}\ {\isacharparenleft}{\kern0pt}\isafree{jiT}\ {\isacharparenleft}{\kern0pt}\isafree{jInl}\ \isavar{a}{\isacharparenright}{\kern0pt}\ \isavar{C}{\isacharparenright}{\kern0pt}\isasep\isanewline%
}%
\SNIP{Hybrids-Paper-Statements:thm:gml-s-pl-rules-10}{%
{\isasymlbrakk}\isaconst{gml{\isacharunderscore}{\kern0pt}Ty}\ \isavar{{\isasymGamma}}\ \isavar{A}{\isacharsemicolon}{\kern0pt}\ \isaconst{gml{\isacharunderscore}{\kern0pt}Ty}\ \isavar{{\isasymGamma}}\ \isavar{B}{\isacharsemicolon}{\kern0pt}\ \isaconst{gml{\isacharunderscore}{\kern0pt}Ty}\ {\isacharparenleft}{\kern0pt}\isafree{jPlus}\ \isavar{A}\ \isavar{B}\ {\isacharhash}{\kern0pt}\ \isavar{{\isasymGamma}}{\isacharparenright}{\kern0pt}\ \isavar{C}{\isacharsemicolon}{\kern0pt}\ \isaconst{gml{\isacharunderscore}{\kern0pt}El}\ {\isacharparenleft}{\kern0pt}\isavar{A}\ {\isacharhash}{\kern0pt}\ \isavar{{\isasymGamma}}{\isacharparenright}{\kern0pt}\ \isavar{d}\ {\isacharparenleft}{\kern0pt}\isafree{jmInl}\ \isavar{C}{\isacharparenright}{\kern0pt}{\isacharsemicolon}{\kern0pt}\ \isaconst{gml{\isacharunderscore}{\kern0pt}El}\ {\isacharparenleft}{\kern0pt}\isavar{B}\ {\isacharhash}{\kern0pt}\ \isavar{{\isasymGamma}}{\isacharparenright}{\kern0pt}\ \isavar{e}\ {\isacharparenleft}{\kern0pt}\isafree{jmInr}\ \isavar{C}{\isacharparenright}{\kern0pt}{\isacharsemicolon}{\kern0pt}\ \isaconst{gml{\isacharunderscore}{\kern0pt}El}\ \isavar{{\isasymGamma}}\ \isavar{b}\ \isavar{B}{\isasymrbrakk}\ {\isasymLongrightarrow}\ \isaconst{gml{\isacharunderscore}{\kern0pt}ElEq}\ \isavar{{\isasymGamma}}\ {\isacharparenleft}{\kern0pt}\isafree{jCase}\ \isavar{C}\ \isavar{d}\ \isavar{e}\ {\isacharparenleft}{\kern0pt}\isafree{jInr}\ \isavar{b}{\isacharparenright}{\kern0pt}{\isacharparenright}{\kern0pt}\ {\isacharparenleft}{\kern0pt}\isafree{jiO}\ \isavar{b}\ \isavar{e}{\isacharparenright}{\kern0pt}\ {\isacharparenleft}{\kern0pt}\isafree{jiT}\ {\isacharparenleft}{\kern0pt}\isafree{jInr}\ \isavar{b}{\isacharparenright}{\kern0pt}\ \isavar{C}{\isacharparenright}{\kern0pt}}%
}%
\SNIP{Hybrids-Paper-Statements:context:gml-jsg-0}{%
\isakeywordONE{context}\isamarkupfalse%
\ gml{\isacharunderscore}{\kern0pt}jsg%
}%
\SNIP{Hybrids-Paper-Statements:thm:gml-s-sg-rules-0}{%
\isakeywordONE{thm}\isamarkupfalse%
\ gml{\isacharunderscore}{\kern0pt}s{\isacharunderscore}{\kern0pt}sg{\isacharunderscore}{\kern0pt}rules%
\isanewline%
}%
\SNIP{Hybrids-Paper-Statements:thm:gml-s-sg-rules-1}{%
\isa{{\isasymlbrakk}\isaconst{gml{\isacharunderscore}{\kern0pt}Ty}\ \isavar{{\isasymGamma}}\ \isavar{A}{\isacharsemicolon}{\kern0pt}\ \isaconst{gml{\isacharunderscore}{\kern0pt}Ty}\ {\isacharparenleft}{\kern0pt}\isavar{A}\ {\isacharhash}{\kern0pt}\ \isavar{{\isasymGamma}}{\isacharparenright}{\kern0pt}\ \isavar{B}{\isasymrbrakk}\ {\isasymLongrightarrow}\ \isaconst{gml{\isacharunderscore}{\kern0pt}Ty}\ \isavar{{\isasymGamma}}\ {\isacharparenleft}{\kern0pt}\isafree{jSig}\ \isavar{A}\ \isavar{B}{\isacharparenright}{\kern0pt}\isasep\isanewline%
}%
\SNIP{Hybrids-Paper-Statements:thm:gml-s-sg-rules-2}{%
{\isasymlbrakk}\isaconst{gml{\isacharunderscore}{\kern0pt}TyEq}\ \isavar{{\isasymGamma}}\ \isavar{A}\ \isavar{A{\isacharprime}{\kern0pt}}{\isacharsemicolon}{\kern0pt}\ \isaconst{gml{\isacharunderscore}{\kern0pt}TyEq}\ {\isacharparenleft}{\kern0pt}\isavar{A}\ {\isacharhash}{\kern0pt}\ \isavar{{\isasymGamma}}{\isacharparenright}{\kern0pt}\ \isavar{B}\ \isavar{B{\isacharprime}{\kern0pt}}{\isasymrbrakk}\ {\isasymLongrightarrow}\ \isaconst{gml{\isacharunderscore}{\kern0pt}TyEq}\ \isavar{{\isasymGamma}}\ {\isacharparenleft}{\kern0pt}\isafree{jSig}\ \isavar{A}\ \isavar{B}{\isacharparenright}{\kern0pt}\ {\isacharparenleft}{\kern0pt}\isafree{jSig}\ \isavar{A{\isacharprime}{\kern0pt}}\ \isavar{B{\isacharprime}{\kern0pt}}{\isacharparenright}{\kern0pt}\isasep\isanewline%
}%
\SNIP{Hybrids-Paper-Statements:thm:gml-s-sg-rules-3}{%
{\isasymlbrakk}\isaconst{gml{\isacharunderscore}{\kern0pt}Ty}\ {\isacharparenleft}{\kern0pt}\isavar{A}\ {\isacharhash}{\kern0pt}\ \isavar{{\isasymGamma}}{\isacharparenright}{\kern0pt}\ \isavar{B}{\isacharsemicolon}{\kern0pt}\ \isaconst{gml{\isacharunderscore}{\kern0pt}El}\ \isavar{{\isasymGamma}}\ \isavar{a}\ \isavar{A}{\isacharsemicolon}{\kern0pt}\ \isaconst{gml{\isacharunderscore}{\kern0pt}El}\ \isavar{{\isasymGamma}}\ \isavar{b}\ {\isacharparenleft}{\kern0pt}\isafree{jiT}\ \isavar{a}\ \isavar{B}{\isacharparenright}{\kern0pt}{\isasymrbrakk}\ {\isasymLongrightarrow}\ \isaconst{gml{\isacharunderscore}{\kern0pt}El}\ \isavar{{\isasymGamma}}\ {\isacharparenleft}{\kern0pt}\isafree{jPair}\ \isavar{a}\ \isavar{b}{\isacharparenright}{\kern0pt}\ {\isacharparenleft}{\kern0pt}\isafree{jSig}\ \isavar{A}\ \isavar{B}{\isacharparenright}{\kern0pt}\isasep\isanewline%
}%
\SNIP{Hybrids-Paper-Statements:thm:gml-s-sg-rules-4}{%
{\isasymlbrakk}\isaconst{gml{\isacharunderscore}{\kern0pt}Ty}\ {\isacharparenleft}{\kern0pt}\isavar{A}\ {\isacharhash}{\kern0pt}\ \isavar{{\isasymGamma}}{\isacharparenright}{\kern0pt}\ \isavar{B}{\isacharsemicolon}{\kern0pt}\ \isaconst{gml{\isacharunderscore}{\kern0pt}ElEq}\ \isavar{{\isasymGamma}}\ \isavar{a}\ \isavar{a{\isacharprime}{\kern0pt}}\ \isavar{A}{\isacharsemicolon}{\kern0pt}\ \isaconst{gml{\isacharunderscore}{\kern0pt}ElEq}\ \isavar{{\isasymGamma}}\ \isavar{b}\ \isavar{b{\isacharprime}{\kern0pt}}\ {\isacharparenleft}{\kern0pt}\isafree{jiT}\ \isavar{a}\ \isavar{B}{\isacharparenright}{\kern0pt}{\isasymrbrakk}\ {\isasymLongrightarrow}\ \isaconst{gml{\isacharunderscore}{\kern0pt}ElEq}\ \isavar{{\isasymGamma}}\ {\isacharparenleft}{\kern0pt}\isafree{jPair}\ \isavar{a}\ \isavar{b}{\isacharparenright}{\kern0pt}\ {\isacharparenleft}{\kern0pt}\isafree{jPair}\ \isavar{a{\isacharprime}{\kern0pt}}\ \isavar{b{\isacharprime}{\kern0pt}}{\isacharparenright}{\kern0pt}\ {\isacharparenleft}{\kern0pt}\isafree{jSig}\ \isavar{A}\ \isavar{B}{\isacharparenright}{\kern0pt}\isasep\isanewline%
}%
\SNIP{Hybrids-Paper-Statements:thm:gml-s-sg-rules-5}{%
{\isasymlbrakk}\isaconst{gml{\isacharunderscore}{\kern0pt}Ty}\ \isavar{{\isasymGamma}}\ \isavar{A}{\isacharsemicolon}{\kern0pt}\ \isaconst{gml{\isacharunderscore}{\kern0pt}Ty}\ {\isacharparenleft}{\kern0pt}\isavar{A}\ {\isacharhash}{\kern0pt}\ \isavar{{\isasymGamma}}{\isacharparenright}{\kern0pt}\ \isavar{B}{\isacharsemicolon}{\kern0pt}\ \isaconst{gml{\isacharunderscore}{\kern0pt}Ty}\ {\isacharparenleft}{\kern0pt}\isafree{jSig}\ \isavar{A}\ \isavar{B}\ {\isacharhash}{\kern0pt}\ \isavar{{\isasymGamma}}{\isacharparenright}{\kern0pt}\ \isavar{C}{\isacharsemicolon}{\kern0pt}\ \isaconst{gml{\isacharunderscore}{\kern0pt}El}\ {\isacharparenleft}{\kern0pt}\isavar{B}\ {\isacharhash}{\kern0pt}\ \isavar{A}\ {\isacharhash}{\kern0pt}\ \isavar{{\isasymGamma}}{\isacharparenright}{\kern0pt}\ \isavar{d}\ {\isacharparenleft}{\kern0pt}\isafree{jmPair}\ \isavar{C}{\isacharparenright}{\kern0pt}{\isacharsemicolon}{\kern0pt}\ \isaconst{gml{\isacharunderscore}{\kern0pt}El}\ \isavar{{\isasymGamma}}\ \isavar{c}\ {\isacharparenleft}{\kern0pt}\isafree{jSig}\ \isavar{A}\ \isavar{B}{\isacharparenright}{\kern0pt}{\isasymrbrakk}\ {\isasymLongrightarrow}\ \isaconst{gml{\isacharunderscore}{\kern0pt}El}\ \isavar{{\isasymGamma}}\ {\isacharparenleft}{\kern0pt}\isafree{jSpl}\ \isavar{C}\ \isavar{d}\ \isavar{c}{\isacharparenright}{\kern0pt}\ {\isacharparenleft}{\kern0pt}\isafree{jiT}\ \isavar{c}\ \isavar{C}{\isacharparenright}{\kern0pt}\isasep\isanewline%
}%
\SNIP{Hybrids-Paper-Statements:thm:gml-s-sg-rules-6}{%
{\isasymlbrakk}\isaconst{gml{\isacharunderscore}{\kern0pt}Ty}\ \isavar{{\isasymGamma}}\ \isavar{A}{\isacharsemicolon}{\kern0pt}\ \isaconst{gml{\isacharunderscore}{\kern0pt}Ty}\ {\isacharparenleft}{\kern0pt}\isavar{A}\ {\isacharhash}{\kern0pt}\ \isavar{{\isasymGamma}}{\isacharparenright}{\kern0pt}\ \isavar{B}{\isacharsemicolon}{\kern0pt}\ \isaconst{gml{\isacharunderscore}{\kern0pt}Ty}\ {\isacharparenleft}{\kern0pt}\isafree{jSig}\ \isavar{A}\ \isavar{B}\ {\isacharhash}{\kern0pt}\ \isavar{{\isasymGamma}}{\isacharparenright}{\kern0pt}\ \isavar{C}{\isacharsemicolon}{\kern0pt}\ \isaconst{gml{\isacharunderscore}{\kern0pt}TyEq}\ {\isacharparenleft}{\kern0pt}\isafree{jSig}\ \isavar{A}\ \isavar{B}\ {\isacharhash}{\kern0pt}\ \isavar{{\isasymGamma}}{\isacharparenright}{\kern0pt}\ \isavar{C}\ \isavar{C{\isacharprime}{\kern0pt}}{\isacharsemicolon}{\kern0pt}\ \isaconst{gml{\isacharunderscore}{\kern0pt}ElEq}\ {\isacharparenleft}{\kern0pt}\isavar{B}\ {\isacharhash}{\kern0pt}\ \isavar{A}\ {\isacharhash}{\kern0pt}\ \isavar{{\isasymGamma}}{\isacharparenright}{\kern0pt}\ \isavar{d}\ \isavar{d{\isacharprime}{\kern0pt}}\ {\isacharparenleft}{\kern0pt}\isafree{jmPair}\ \isavar{C}{\isacharparenright}{\kern0pt}{\isacharsemicolon}{\kern0pt}\ \isaconst{gml{\isacharunderscore}{\kern0pt}ElEq}\ \isavar{{\isasymGamma}}\ \isavar{c}\ \isavar{c{\isacharprime}{\kern0pt}}\ {\isacharparenleft}{\kern0pt}\isafree{jSig}\ \isavar{A}\ \isavar{B}{\isacharparenright}{\kern0pt}{\isasymrbrakk}\ {\isasymLongrightarrow}\ \isaconst{gml{\isacharunderscore}{\kern0pt}ElEq}\ \isavar{{\isasymGamma}}\ {\isacharparenleft}{\kern0pt}\isafree{jSpl}\ \isavar{C}\ \isavar{d}\ \isavar{c}{\isacharparenright}{\kern0pt}\ {\isacharparenleft}{\kern0pt}\isafree{jSpl}\ \isavar{C{\isacharprime}{\kern0pt}}\ \isavar{d{\isacharprime}{\kern0pt}}\ \isavar{c{\isacharprime}{\kern0pt}}{\isacharparenright}{\kern0pt}\ {\isacharparenleft}{\kern0pt}\isafree{jiT}\ \isavar{c}\ \isavar{C}{\isacharparenright}{\kern0pt}\isasep\isanewline%
}%
\SNIP{Hybrids-Paper-Statements:thm:gml-s-sg-rules-7}{%
{\isasymlbrakk}\isaconst{gml{\isacharunderscore}{\kern0pt}Ty}\ \isavar{{\isasymGamma}}\ \isavar{A}{\isacharsemicolon}{\kern0pt}\ \isaconst{gml{\isacharunderscore}{\kern0pt}Ty}\ {\isacharparenleft}{\kern0pt}\isavar{A}\ {\isacharhash}{\kern0pt}\ \isavar{{\isasymGamma}}{\isacharparenright}{\kern0pt}\ \isavar{B}{\isacharsemicolon}{\kern0pt}\ \isaconst{gml{\isacharunderscore}{\kern0pt}Ty}\ {\isacharparenleft}{\kern0pt}\isafree{jSig}\ \isavar{A}\ \isavar{B}\ {\isacharhash}{\kern0pt}\ \isavar{{\isasymGamma}}{\isacharparenright}{\kern0pt}\ \isavar{C}{\isacharsemicolon}{\kern0pt}\ \isaconst{gml{\isacharunderscore}{\kern0pt}El}\ {\isacharparenleft}{\kern0pt}\isavar{B}\ {\isacharhash}{\kern0pt}\ \isavar{A}\ {\isacharhash}{\kern0pt}\ \isavar{{\isasymGamma}}{\isacharparenright}{\kern0pt}\ \isavar{d}\ {\isacharparenleft}{\kern0pt}\isafree{jmPair}\ \isavar{C}{\isacharparenright}{\kern0pt}{\isacharsemicolon}{\kern0pt}\ \isaconst{gml{\isacharunderscore}{\kern0pt}El}\ \isavar{{\isasymGamma}}\ \isavar{a}\ \isavar{A}{\isacharsemicolon}{\kern0pt}\ \isaconst{gml{\isacharunderscore}{\kern0pt}El}\ \isavar{{\isasymGamma}}\ \isavar{b}\ {\isacharparenleft}{\kern0pt}\isafree{jiT}\ \isavar{a}\ \isavar{B}{\isacharparenright}{\kern0pt}{\isasymrbrakk}\ {\isasymLongrightarrow}\ \isaconst{gml{\isacharunderscore}{\kern0pt}ElEq}\ \isavar{{\isasymGamma}}\ {\isacharparenleft}{\kern0pt}\isafree{jSpl}\ \isavar{C}\ \isavar{d}\ {\isacharparenleft}{\kern0pt}\isafree{jPair}\ \isavar{a}\ \isavar{b}{\isacharparenright}{\kern0pt}{\isacharparenright}{\kern0pt}\ {\isacharparenleft}{\kern0pt}\isafree{ji{\isadigit{2}}O}\ \isavar{a}\ \isavar{b}\ \isavar{d}{\isacharparenright}{\kern0pt}\ {\isacharparenleft}{\kern0pt}\isafree{jiT}\ {\isacharparenleft}{\kern0pt}\isafree{jPair}\ \isavar{a}\ \isavar{b}{\isacharparenright}{\kern0pt}\ \isavar{C}{\isacharparenright}{\kern0pt}}%
}%
\SNIP{Hybrids-Paper-Statements:context:gml-rulesG-0}{%
\isakeywordONE{context}\isamarkupfalse%
\ gml{\isacharunderscore}{\kern0pt}rulesG%
}%
\SNIP{Hybrids-Paper-Statements:thm:gml-soundG-0}{%
\isakeywordONE{thm}\isamarkupfalse%
\ gml{\isacharunderscore}{\kern0pt}soundG%
\isanewline%
}%
\SNIP{Hybrids-Paper-Statements:thm:gml-soundG-1}{%
\isa{\isaconst{gml{\isacharunderscore}{\kern0pt}derGF}\ \isafree{g}\ \isavar{n}\ \isavar{J}\ {\isasymLongrightarrow}\ \isaconst{gml{\isacharunderscore}{\kern0pt}gholds}\ \isavar{J}}%
}%
\SNIP{Hybrids-Paper-Statements:context:gml-ufsig-0}{%
\isakeywordONE{context}\isamarkupfalse%
\ gml{\isacharunderscore}{\kern0pt}ufsig%
}%
\SNIP{Hybrids-Paper-Statements:thm:gml-u-code-dec-0}{%
\isakeywordONE{thm}\isamarkupfalse%
\ gml{\isacharunderscore}{\kern0pt}u{\isacharunderscore}{\kern0pt}code{\isacharunderscore}{\kern0pt}dec%
\isanewline%
}%
\SNIP{Hybrids-Paper-Statements:thm:gml-u-code-dec-1}{%
\isa{\isaconst{gml{\isacharunderscore}{\kern0pt}ucT}\ \isavar{{\isasymtau}}\ \isavar{u}\ {\isacharparenleft}{\kern0pt}\isaconst{gmluT}\ {\isacharparenleft}{\kern0pt}\isaconst{gmluCPi}\ \isavar{a}\ \isavar{b}{\isacharparenright}{\kern0pt}{\isacharparenright}{\kern0pt}\ {\isacharequal}{\kern0pt}\ \isaconst{gml{\isacharunderscore}{\kern0pt}ucT}\ \isavar{{\isasymtau}}\ \isavar{u}\ {\isacharparenleft}{\kern0pt}\isaconst{gmluPi}\ {\isacharparenleft}{\kern0pt}\isaconst{gmluT}\ \isavar{a}{\isacharparenright}{\kern0pt}\ {\isacharparenleft}{\kern0pt}\isaconst{gmluT}\ \isavar{b}{\isacharparenright}{\kern0pt}{\isacharparenright}{\kern0pt}\isasep\isanewline%
}%
\SNIP{Hybrids-Paper-Statements:thm:gml-u-code-dec-2}{%
\isaconst{gml{\isacharunderscore}{\kern0pt}ucT}\ \isavar{{\isasymtau}}\ \isavar{u}\ {\isacharparenleft}{\kern0pt}\isaconst{gmluT}\ {\isacharparenleft}{\kern0pt}\isaconst{gmluCSig}\ \isavar{a}\ \isavar{b}{\isacharparenright}{\kern0pt}{\isacharparenright}{\kern0pt}\ {\isacharequal}{\kern0pt}\ \isaconst{gml{\isacharunderscore}{\kern0pt}ucT}\ \isavar{{\isasymtau}}\ \isavar{u}\ {\isacharparenleft}{\kern0pt}\isaconst{gmluSig}\ {\isacharparenleft}{\kern0pt}\isaconst{gmluT}\ \isavar{a}{\isacharparenright}{\kern0pt}\ {\isacharparenleft}{\kern0pt}\isaconst{gmluT}\ \isavar{b}{\isacharparenright}{\kern0pt}{\isacharparenright}{\kern0pt}\isasep\isanewline%
}%
\SNIP{Hybrids-Paper-Statements:thm:gml-u-code-dec-3}{%
\isaconst{gml{\isacharunderscore}{\kern0pt}ucT}\ \isavar{{\isasymtau}}\ \isavar{u}\ {\isacharparenleft}{\kern0pt}\isaconst{gmluT}\ {\isacharparenleft}{\kern0pt}\isaconst{gmluCPlus}\ \isavar{a}\ \isavar{b}{\isacharparenright}{\kern0pt}{\isacharparenright}{\kern0pt}\ {\isacharequal}{\kern0pt}\ \isaconst{gml{\isacharunderscore}{\kern0pt}ucT}\ \isavar{{\isasymtau}}\ \isavar{u}\ {\isacharparenleft}{\kern0pt}\isaconst{gmluPlus}\ {\isacharparenleft}{\kern0pt}\isaconst{gmluT}\ \isavar{a}{\isacharparenright}{\kern0pt}\ {\isacharparenleft}{\kern0pt}\isaconst{gmluT}\ \isavar{b}{\isacharparenright}{\kern0pt}{\isacharparenright}{\kern0pt}\isasep\isanewline%
}%
\SNIP{Hybrids-Paper-Statements:thm:gml-u-code-dec-4}{%
\isaconst{gml{\isacharunderscore}{\kern0pt}ucT}\ \isavar{{\isasymtau}}\ \isavar{u}\ {\isacharparenleft}{\kern0pt}\isaconst{gmluT}\ {\isacharparenleft}{\kern0pt}\isaconst{gmluCId}\ \isavar{a}\ \isavar{x}\ \isavar{y}{\isacharparenright}{\kern0pt}{\isacharparenright}{\kern0pt}\ {\isacharequal}{\kern0pt}\ \isaconst{gml{\isacharunderscore}{\kern0pt}ucT}\ \isavar{{\isasymtau}}\ \isavar{u}\ {\isacharparenleft}{\kern0pt}\isaconst{gmluId}\ {\isacharparenleft}{\kern0pt}\isaconst{gmluT}\ \isavar{a}{\isacharparenright}{\kern0pt}\ \isavar{x}\ \isavar{y}{\isacharparenright}{\kern0pt}\isasep\isanewline%
}%
\SNIP{Hybrids-Paper-Statements:thm:gml-u-code-dec-5}{%
\isaconst{gml{\isacharunderscore}{\kern0pt}ucT}\ \isavar{{\isasymtau}}\ \isavar{u}\ {\isacharparenleft}{\kern0pt}\isaconst{gmluT}\ {\isacharparenleft}{\kern0pt}\isaconst{gmluCFin}\ \isavar{k}{\isacharparenright}{\kern0pt}{\isacharparenright}{\kern0pt}\ {\isacharequal}{\kern0pt}\ \isaconst{gml{\isacharunderscore}{\kern0pt}ucT}\ \isavar{{\isasymtau}}\ \isavar{u}\ {\isacharparenleft}{\kern0pt}\isaconst{gmluFin}\ \isavar{k}{\isacharparenright}{\kern0pt}\isasep\isanewline%
}%
\SNIP{Hybrids-Paper-Statements:thm:gml-u-code-dec-6}{%
\isaconst{gml{\isacharunderscore}{\kern0pt}ucT}\ \isavar{{\isasymtau}}\ \isavar{u}\ {\isacharparenleft}{\kern0pt}\isaconst{gmluT}\ \isaconst{gmluCNat}{\isacharparenright}{\kern0pt}\ {\isacharequal}{\kern0pt}\ \isaconst{gml{\isacharunderscore}{\kern0pt}ucT}\ \isavar{{\isasymtau}}\ \isavar{u}\ \isaconst{gmluNat}}%
}%
\SNIP{Hybrids-Paper-Statements:context:gz-fpmodel-core+2-0}{%
\isakeywordONE{context}\isamarkupfalse%
\ gz{\isacharunderscore}{\kern0pt}fpmodel{\isacharunderscore}{\kern0pt}core%
}%
\SNIP{Hybrids-Paper-Statements:thm:gml-u-fin-no01-0}{%
\isakeywordONE{thm}\isamarkupfalse%
\ gml{\isacharunderscore}{\kern0pt}u{\isacharunderscore}{\kern0pt}fin{\isacharunderscore}{\kern0pt}no{\isadigit{0}}{\isadigit{1}}%
\isanewline%
}%
\SNIP{Hybrids-Paper-Statements:thm:gml-u-fin-no01-1}{%
\isa{\isaconst{gml{\isacharunderscore}{\kern0pt}psat}\ \isavar{{\isasymeta}}\ \isaconst{gml{\isacharunderscore}{\kern0pt}uZF}\ \isaconst{True}\ {\isasymLongrightarrow}\ {\isasymnot}\ \isaconst{gzf{\isacharunderscore}{\kern0pt}ent}\ {\isacharbraceleft}{\kern0pt}{\isacharbraceright}{\kern0pt}\ {\isacharbraceleft}{\kern0pt}{\isacharbar}{\kern0pt}\isaconst{gzS}\ \isactrlbold v\isactrlsub {\isadigit{0}}{\isacharcomma}{\kern0pt}\ \isaconst{gml{\isacharunderscore}{\kern0pt}uZF}{\isacharbar}{\kern0pt}{\isacharbraceright}{\kern0pt}\ {\isacharparenleft}{\kern0pt}\isactrlbold {\isadigit{0}}\ \isactrlbold {\isacharequal}{\kern0pt}\ \isactrlbold {\isadigit{1}}{\isacharparenright}{\kern0pt}}%
}%
\SNIP{Hybrids-Paper-Statements:thm:gtg-ac-true-0}{%
\isakeywordONE{thm}\isamarkupfalse%
\ gtg{\isacharunderscore}{\kern0pt}ac{\isacharunderscore}{\kern0pt}true%
\isanewline%
}%
\SNIP{Hybrids-Paper-Statements:thm:gtg-ac-true-1}{%
\isa{\isaconst{gml{\isacharunderscore}{\kern0pt}psat}\ {\isacharparenleft}{\kern0pt}{\isasymlambda}{\isacharunderscore}{\kern0pt}{\isachardot}{\kern0pt}\ \isavar{u}{\isacharparenright}{\kern0pt}\ \isaconst{gml{\isacharunderscore}{\kern0pt}uZ}\ \isaconst{True}\ {\isasymLongrightarrow}\ \isaconst{gtg{\isacharunderscore}{\kern0pt}zv}\ {\isacharparenleft}{\kern0pt}{\isasymlambda}\isabound{z}{\isachardot}{\kern0pt}\ \isafree{mem}\ \isabound{z}\ \isavar{u}{\isacharparenright}{\kern0pt}\ \isafree{mem}\ \isavar{{\isasymeta}}\ {\isacharparenleft}{\kern0pt}\isaconst{zf{\isacharunderscore}{\kern0pt}syntax{\isachardot}{\kern0pt}zf{\isacharunderscore}{\kern0pt}ac}\ {\isasymlbrace}\isaconst{roNot}{\isasymrbrace}\ {\isasymlbrace}\isaconst{roOr}{\isasymrbrace}\ {\isasymlbrace}\isaconst{roEq}{\isasymrbrace}\ {\isadigit{1}}{\isadigit{0}}\ {\isadigit{1}}{\isadigit{1}}{\isacharparenright}{\kern0pt}}%
}%
\SNIP{Hybrids-Paper-Statements:thm:gtg-pibCh-gzJW-0}{%
\isakeywordONE{thm}\isamarkupfalse%
\ gtg{\isacharunderscore}{\kern0pt}pibCh{\isacharunderscore}{\kern0pt}gzJW%
\isanewline%
}%
\SNIP{Hybrids-Paper-Statements:thm:gtg-pibCh-gzJW-1}{%
\isa{\isaconst{gtg{\isacharunderscore}{\kern0pt}pibCh}\ \isaconst{gzS}\ \isaconst{gzEq}\ \isaconst{gzMem}\ \isaconst{gzAll}\ {\isacharparenleft}{\kern0pt}\isaconst{wftx}\ \isaconst{gzE}{\isacharparenright}{\kern0pt}\ {\isacharparenleft}{\kern0pt}\isaconst{hstepx}\ \isaconst{gzE}{\isacharparenright}{\kern0pt}\ \isaconst{gzJW}\ \isaconst{gzEmp}\ \isaconst{gzPair}\ \isaconst{gzUni}\ \isaconst{gzPow}\ \isaconst{gzSep}\ \isaconst{gzRep}\ \isaconst{gzCh}}%
}%
\SNIP{Hybrids-Paper-Statements:thm:gtg-rep-sem-0}{%
\isakeywordONE{thm}\isamarkupfalse%
\ gtg{\isacharunderscore}{\kern0pt}rep{\isacharunderscore}{\kern0pt}sem%
\isanewline%
}%
\SNIP{Hybrids-Paper-Statements:thm:gtg-rep-sem-1}{%
\isa{{\isasymlbrakk}\isaconst{gtg{\isacharunderscore}{\kern0pt}zv}\ {\isacharparenleft}{\kern0pt}{\isasymlambda}{\isacharunderscore}{\kern0pt}{\isachardot}{\kern0pt}\ \isaconst{True}{\isacharparenright}{\kern0pt}\ \isafree{mem}\ {\isacharparenleft}{\kern0pt}{\isasymlambda}{\isacharunderscore}{\kern0pt}{\isachardot}{\kern0pt}\ \isavar{u}{\isacharparenright}{\kern0pt}\ \isaconst{gtg{\isacharunderscore}{\kern0pt}cUniv{\isadigit{0}}}{\isacharsemicolon}{\kern0pt}\ \isaconst{gtg{\isacharunderscore}{\kern0pt}dfn}\ \isafree{mem}\ \isavar{Q}{\isacharsemicolon}{\kern0pt}\ \isafree{mem}\ \isavar{A}\ \isavar{u}{\isacharsemicolon}{\kern0pt}\ {\isasymAnd}\isabound{x}\ \isabound{y}\ \isabound{z}{\isachardot}{\kern0pt}\ {\isasymlbrakk}\isafree{mem}\ \isabound{x}\ \isavar{u}{\isacharsemicolon}{\kern0pt}\ \isafree{mem}\ \isabound{y}\ \isavar{u}{\isacharsemicolon}{\kern0pt}\ \isafree{mem}\ \isabound{z}\ \isavar{u}{\isacharsemicolon}{\kern0pt}\ \isafree{mem}\ \isabound{x}\ \isavar{A}{\isacharsemicolon}{\kern0pt}\ \isavar{Q}\ {\isacharparenleft}{\kern0pt}\isaconst{case{\isacharunderscore}{\kern0pt}nat}\ \isabound{x}\ {\isacharparenleft}{\kern0pt}\isaconst{case{\isacharunderscore}{\kern0pt}nat}\ \isabound{y}\ \isavar{{\isasymrho}{\isadigit{0}}{\isachardot}{\kern0pt}{\isadigit{0}}}{\isacharparenright}{\kern0pt}{\isacharparenright}{\kern0pt}{\isacharsemicolon}{\kern0pt}\ \isavar{Q}\ {\isacharparenleft}{\kern0pt}\isaconst{case{\isacharunderscore}{\kern0pt}nat}\ \isabound{x}\ {\isacharparenleft}{\kern0pt}\isaconst{case{\isacharunderscore}{\kern0pt}nat}\ \isabound{z}\ \isavar{{\isasymrho}{\isadigit{0}}{\isachardot}{\kern0pt}{\isadigit{0}}}{\isacharparenright}{\kern0pt}{\isacharparenright}{\kern0pt}{\isasymrbrakk}\ {\isasymLongrightarrow}\ \isabound{y}\ {\isacharequal}{\kern0pt}\ \isabound{z}{\isasymrbrakk}\ {\isasymLongrightarrow}\ {\isasymexists}\isabound{B}{\isachardot}{\kern0pt}\ \isafree{mem}\ \isabound{B}\ \isavar{u}\ {\isasymand}\ {\isacharparenleft}{\kern0pt}{\isasymforall}\isabound{w}{\isachardot}{\kern0pt}\ \isafree{mem}\ \isabound{w}\ \isavar{u}\ {\isasymlongrightarrow}\ \isafree{mem}\ \isabound{w}\ \isabound{B}\ {\isacharequal}{\kern0pt}\ {\isacharparenleft}{\kern0pt}{\isasymexists}\isabound{x}{\isachardot}{\kern0pt}\ \isafree{mem}\ \isabound{x}\ \isavar{u}\ {\isasymand}\ \isafree{mem}\ \isabound{x}\ \isavar{A}\ {\isasymand}\ \isavar{Q}\ {\isacharparenleft}{\kern0pt}\isaconst{case{\isacharunderscore}{\kern0pt}nat}\ \isabound{x}\ {\isacharparenleft}{\kern0pt}\isaconst{case{\isacharunderscore}{\kern0pt}nat}\ \isabound{w}\ \isavar{{\isasymrho}{\isadigit{0}}{\isachardot}{\kern0pt}{\isadigit{0}}}{\isacharparenright}{\kern0pt}{\isacharparenright}{\kern0pt}{\isacharparenright}{\kern0pt}{\isacharparenright}{\kern0pt}}%
}%
\SNIP{Hybrids-Paper-Statements:thm:gtg-univ-zf-true-0}{%
\isakeywordONE{thm}\isamarkupfalse%
\ gtg{\isacharunderscore}{\kern0pt}univ{\isacharunderscore}{\kern0pt}zf{\isacharunderscore}{\kern0pt}true%
\isanewline%
}%
\SNIP{Hybrids-Paper-Statements:thm:gtg-univ-zf-true-1}{%
\isa{{\isasymlbrakk}\isaconst{gml{\isacharunderscore}{\kern0pt}psat}\ {\isacharparenleft}{\kern0pt}{\isasymlambda}{\isacharunderscore}{\kern0pt}{\isachardot}{\kern0pt}\ \isavar{u}{\isacharparenright}{\kern0pt}\ \isaconst{gml{\isacharunderscore}{\kern0pt}uZ}\ \isaconst{True}{\isacharsemicolon}{\kern0pt}\ \isaconst{gtg{\isacharunderscore}{\kern0pt}zfax}\ \isavar{ax}{\isasymrbrakk}\ {\isasymLongrightarrow}\ \isaconst{gtg{\isacharunderscore}{\kern0pt}zv}\ {\isacharparenleft}{\kern0pt}{\isasymlambda}\isabound{z}{\isachardot}{\kern0pt}\ \isafree{mem}\ \isabound{z}\ \isavar{u}{\isacharparenright}{\kern0pt}\ \isafree{mem}\ \isavar{{\isasymeta}}\ \isavar{ax}}%
}%
\SNIP{Hybrids-Paper-Statements:thm:gzf-ent-gzJW-fin-A-0}{%
\isakeywordONE{thm}\isamarkupfalse%
\ gzf{\isacharunderscore}{\kern0pt}ent{\isacharunderscore}{\kern0pt}gzJW{\isacharunderscore}{\kern0pt}fin{\isacharunderscore}{\kern0pt}A%
\isanewline%
}%
\SNIP{Hybrids-Paper-Statements:thm:gzf-ent-gzJW-fin-A-1}{%
\isa{{\isasymlbrakk}\isaconst{PInf}\ {\isasymnotin}\ \isavar{gp}{\isacharsemicolon}{\kern0pt}\ \isaconst{gzf{\isacharunderscore}{\kern0pt}ent}\ \isavar{gp}\ \isavar{{\isasymGamma}}\ \isavar{c}{\isasymrbrakk}\ {\isasymLongrightarrow}\ \isaconst{gzJW}\ \isavar{{\isasymGamma}}\ \isavar{c}}%
}%
\SNIP{Hybrids-Paper-Statements:context:gz-fpmodel+2-0}{%
\isakeywordONE{context}\isamarkupfalse%
\ gz{\isacharunderscore}{\kern0pt}fpmodel%
}%
\SNIP{Hybrids-Paper-Statements:thm:gml-u-no01-0}{%
\isakeywordONE{thm}\isamarkupfalse%
\ gml{\isacharunderscore}{\kern0pt}u{\isacharunderscore}{\kern0pt}no{\isadigit{0}}{\isadigit{1}}%
\isanewline%
}%
\SNIP{Hybrids-Paper-Statements:thm:gml-u-no01-1}{%
\isa{\isaconst{gml{\isacharunderscore}{\kern0pt}psat}\ \isavar{{\isasymeta}}\ \isaconst{gml{\isacharunderscore}{\kern0pt}uZ}\ \isaconst{True}\ {\isasymLongrightarrow}\ {\isasymnot}\ \isaconst{gzf{\isacharunderscore}{\kern0pt}ent}\ \isavar{gp}\ {\isacharbraceleft}{\kern0pt}{\isacharbar}{\kern0pt}\isaconst{gzS}\ \isactrlbold v\isactrlsub {\isadigit{0}}{\isacharcomma}{\kern0pt}\ \isaconst{gml{\isacharunderscore}{\kern0pt}uZ}{\isacharbar}{\kern0pt}{\isacharbraceright}{\kern0pt}\ {\isacharparenleft}{\kern0pt}\isactrlbold {\isadigit{0}}\ \isactrlbold {\isacharequal}{\kern0pt}\ \isactrlbold {\isadigit{1}}{\isacharparenright}{\kern0pt}}%
}%
\SNIP{Hybrids-Paper-Statements:thm:gzf-ent-gzJW-A-0}{%
\isakeywordONE{thm}\isamarkupfalse%
\ gzf{\isacharunderscore}{\kern0pt}ent{\isacharunderscore}{\kern0pt}gzJW{\isacharunderscore}{\kern0pt}A%
\isanewline%
}%
\SNIP{Hybrids-Paper-Statements:thm:gzf-ent-gzJW-A-1}{%
\isa{\isaconst{gzf{\isacharunderscore}{\kern0pt}ent}\ \isavar{gp}\ \isavar{{\isasymGamma}}\ \isavar{c}\ {\isasymLongrightarrow}\ \isaconst{gzJW}\ \isavar{{\isasymGamma}}\ \isavar{c}}%
}%
\SNIP{Hybrids-Paper-Statements:context:gml-urules-0}{%
\isakeywordONE{context}\isamarkupfalse%
\ gml{\isacharunderscore}{\kern0pt}urules%
}%
\SNIP{Hybrids-Paper-Statements:thm:gml-usound-0}{%
\isakeywordONE{thm}\isamarkupfalse%
\ gml{\isacharunderscore}{\kern0pt}usound%
\isanewline%
}%
\SNIP{Hybrids-Paper-Statements:thm:gml-usound-1}{%
\isa{\isaconst{gml{\isacharunderscore}{\kern0pt}uderF}\ \isavar{n}\ \isavar{J}\ {\isasymLongrightarrow}\ \isaconst{gml{\isacharunderscore}{\kern0pt}uholds}\ \isavar{J}}%
}%
\SNIP{Hybrids-Paper-Statements:context:gms-xpi-0}{%
\isakeywordONE{context}\isamarkupfalse%
\ gms{\isacharunderscore}{\kern0pt}xpi%
}%
\SNIP{Hybrids-Paper-Statements:thm:gms-dT-Pi-0}{%
\isakeywordONE{thm}\isamarkupfalse%
\ gms{\isacharunderscore}{\kern0pt}dT{\isacharunderscore}{\kern0pt}Pi%
\isanewline%
}%
\SNIP{Hybrids-Paper-Statements:thm:gms-dT-Pi-1}{%
\isa{\isaconst{gms{\isacharunderscore}{\kern0pt}dT}\ \isavar{{\isasymtau}}\ {\isacharparenleft}{\kern0pt}\isafree{jPi}\ \isavar{A}\ \isavar{B}{\isacharparenright}{\kern0pt}\ {\isacharequal}{\kern0pt}\ \isafree{tPi}\ {\isacharparenleft}{\kern0pt}\isaconst{gms{\isacharunderscore}{\kern0pt}dT}\ \isavar{{\isasymtau}}\ \isavar{A}{\isacharparenright}{\kern0pt}\ {\isacharparenleft}{\kern0pt}\isaconst{gms{\isacharunderscore}{\kern0pt}dT}\ {\isacharparenleft}{\kern0pt}\isaconst{gms{\isacharunderscore}{\kern0pt}sup}\ \isavar{{\isasymtau}}{\isacharparenright}{\kern0pt}\ \isavar{B}{\isacharparenright}{\kern0pt}}%
}%
\SNIP{Hybrids-Paper-Statements:thm:gms-i-appE-0}{%
\isakeywordONE{thm}\isamarkupfalse%
\ gms{\isacharunderscore}{\kern0pt}i{\isacharunderscore}{\kern0pt}appE%
\isanewline%
}%
\SNIP{Hybrids-Paper-Statements:thm:gms-i-appE-1}{%
\isa{{\isasymlbrakk}\isaconst{gms{\isacharunderscore}{\kern0pt}iTy}\ {\isacharparenleft}{\kern0pt}\isavar{A}\ {\isacharhash}{\kern0pt}\ \isavar{{\isasymGamma}}{\isacharparenright}{\kern0pt}\ \isavar{B}{\isacharsemicolon}{\kern0pt}\ \isaconst{gms{\isacharunderscore}{\kern0pt}iEl}\ \isavar{{\isasymGamma}}\ \isavar{f}\ {\isacharparenleft}{\kern0pt}\isafree{jPi}\ \isavar{A}\ \isavar{B}{\isacharparenright}{\kern0pt}{\isacharsemicolon}{\kern0pt}\ \isaconst{gms{\isacharunderscore}{\kern0pt}iEl}\ \isavar{{\isasymGamma}}\ \isavar{a}\ \isavar{A}{\isasymrbrakk}\ {\isasymLongrightarrow}\ \isaconst{gms{\isacharunderscore}{\kern0pt}iEl}\ \isavar{{\isasymGamma}}\ {\isacharparenleft}{\kern0pt}\isafree{jApp}\ \isavar{f}\ \isavar{a}{\isacharparenright}{\kern0pt}\ {\isacharparenleft}{\kern0pt}\isafree{jiT}\ \isavar{a}\ \isavar{B}{\isacharparenright}{\kern0pt}}%
}%
\SNIP{Hybrids-Paper-Statements:thm:gms-i-beta-0}{%
\isakeywordONE{thm}\isamarkupfalse%
\ gms{\isacharunderscore}{\kern0pt}i{\isacharunderscore}{\kern0pt}beta%
\isanewline%
}%
\SNIP{Hybrids-Paper-Statements:thm:gms-i-beta-1}{%
\isa{{\isasymlbrakk}\isaconst{gms{\isacharunderscore}{\kern0pt}iTy}\ {\isacharparenleft}{\kern0pt}\isavar{A}\ {\isacharhash}{\kern0pt}\ \isavar{{\isasymGamma}}{\isacharparenright}{\kern0pt}\ \isavar{B}{\isacharsemicolon}{\kern0pt}\ \isaconst{gms{\isacharunderscore}{\kern0pt}iEl}\ {\isacharparenleft}{\kern0pt}\isavar{A}\ {\isacharhash}{\kern0pt}\ \isavar{{\isasymGamma}}{\isacharparenright}{\kern0pt}\ \isavar{b}\ \isavar{B}{\isacharsemicolon}{\kern0pt}\ \isaconst{gms{\isacharunderscore}{\kern0pt}iEl}\ \isavar{{\isasymGamma}}\ \isavar{a}\ \isavar{A}{\isasymrbrakk}\ {\isasymLongrightarrow}\ \isaconst{gms{\isacharunderscore}{\kern0pt}iElEq}\ \isavar{{\isasymGamma}}\ {\isacharparenleft}{\kern0pt}\isafree{jApp}\ {\isacharparenleft}{\kern0pt}\isafree{jLam}\ \isavar{A}\ \isavar{b}{\isacharparenright}{\kern0pt}\ \isavar{a}{\isacharparenright}{\kern0pt}\ {\isacharparenleft}{\kern0pt}\isafree{jiO}\ \isavar{a}\ \isavar{b}{\isacharparenright}{\kern0pt}\ {\isacharparenleft}{\kern0pt}\isafree{jiT}\ \isavar{a}\ \isavar{B}{\isacharparenright}{\kern0pt}}%
}%
\SNIP{Hybrids-Paper-Statements:thm:s-appE-0}{%
\isakeywordONE{thm}\isamarkupfalse%
\ s{\isacharunderscore}{\kern0pt}appE%
\isanewline%
}%
\SNIP{Hybrids-Paper-Statements:thm:s-appE-1}{%
\isa{{\isasymlbrakk}\isafree{sE}\ \isavar{{\isasymDelta}}\ \isavar{w}\ {\isacharparenleft}{\kern0pt}\isafree{tPi}\ \isavar{X}\ \isavar{Y}{\isacharparenright}{\kern0pt}{\isacharsemicolon}{\kern0pt}\ \isafree{sE}\ \isavar{{\isasymDelta}}\ \isavar{x}\ \isavar{X}{\isacharsemicolon}{\kern0pt}\ \isafree{sT}\ \isavar{{\isasymDelta}}\ {\isacharparenleft}{\kern0pt}\isafree{stT}\ {\isacharparenleft}{\kern0pt}\isaconst{case{\isacharunderscore}{\kern0pt}nat}\ \isavar{x}\ \isafree{sVr}{\isacharparenright}{\kern0pt}\ \isavar{Y}{\isacharparenright}{\kern0pt}{\isasymrbrakk}\ {\isasymLongrightarrow}\ \isafree{sE}\ \isavar{{\isasymDelta}}\ {\isacharparenleft}{\kern0pt}\isafree{tApp}\ \isavar{w}\ \isavar{x}{\isacharparenright}{\kern0pt}\ {\isacharparenleft}{\kern0pt}\isafree{stT}\ {\isacharparenleft}{\kern0pt}\isaconst{case{\isacharunderscore}{\kern0pt}nat}\ \isavar{x}\ \isafree{sVr}{\isacharparenright}{\kern0pt}\ \isavar{Y}{\isacharparenright}{\kern0pt}}%
}%
\SNIP{Hybrids-Paper-Statements:thm:s-appEq-0}{%
\isakeywordONE{thm}\isamarkupfalse%
\ s{\isacharunderscore}{\kern0pt}appEq%
\isanewline%
}%
\SNIP{Hybrids-Paper-Statements:thm:s-appEq-1}{%
\isa{{\isasymlbrakk}\isafree{sEE}\ \isavar{{\isasymDelta}}\ \isavar{w}\ \isavar{w{\isacharprime}{\kern0pt}}\ {\isacharparenleft}{\kern0pt}\isafree{tPi}\ \isavar{X}\ \isavar{Y}{\isacharparenright}{\kern0pt}{\isacharsemicolon}{\kern0pt}\ \isafree{sEE}\ \isavar{{\isasymDelta}}\ \isavar{x}\ \isavar{x{\isacharprime}{\kern0pt}}\ \isavar{X}{\isacharsemicolon}{\kern0pt}\ \isafree{sT}\ \isavar{{\isasymDelta}}\ {\isacharparenleft}{\kern0pt}\isafree{stT}\ {\isacharparenleft}{\kern0pt}\isaconst{case{\isacharunderscore}{\kern0pt}nat}\ \isavar{x}\ \isafree{sVr}{\isacharparenright}{\kern0pt}\ \isavar{Y}{\isacharparenright}{\kern0pt}{\isasymrbrakk}\ {\isasymLongrightarrow}\ \isafree{sEE}\ \isavar{{\isasymDelta}}\ {\isacharparenleft}{\kern0pt}\isafree{tApp}\ \isavar{w}\ \isavar{x}{\isacharparenright}{\kern0pt}\ {\isacharparenleft}{\kern0pt}\isafree{tApp}\ \isavar{w{\isacharprime}{\kern0pt}}\ \isavar{x{\isacharprime}{\kern0pt}}{\isacharparenright}{\kern0pt}\ {\isacharparenleft}{\kern0pt}\isafree{stT}\ {\isacharparenleft}{\kern0pt}\isaconst{case{\isacharunderscore}{\kern0pt}nat}\ \isavar{x}\ \isafree{sVr}{\isacharparenright}{\kern0pt}\ \isavar{Y}{\isacharparenright}{\kern0pt}}%
}%
\SNIP{Hybrids-Paper-Statements:thm:s-beta-0}{%
\isakeywordONE{thm}\isamarkupfalse%
\ s{\isacharunderscore}{\kern0pt}beta%
\isanewline%
}%
\SNIP{Hybrids-Paper-Statements:thm:s-beta-1}{%
\isa{{\isasymlbrakk}\isafree{sE}\ \isavar{{\isasymDelta}}\ \isavar{x}\ \isavar{X}{\isacharsemicolon}{\kern0pt}\ \isafree{sE}\ {\isacharparenleft}{\kern0pt}\isafree{sExt}\ \isavar{X}\ \isavar{{\isasymDelta}}{\isacharparenright}{\kern0pt}\ \isavar{y}\ \isavar{Y}{\isacharsemicolon}{\kern0pt}\ \isafree{sT}\ \isavar{{\isasymDelta}}\ {\isacharparenleft}{\kern0pt}\isafree{stT}\ {\isacharparenleft}{\kern0pt}\isaconst{case{\isacharunderscore}{\kern0pt}nat}\ \isavar{x}\ \isafree{sVr}{\isacharparenright}{\kern0pt}\ \isavar{Y}{\isacharparenright}{\kern0pt}{\isasymrbrakk}\ {\isasymLongrightarrow}\ \isafree{sEE}\ \isavar{{\isasymDelta}}\ {\isacharparenleft}{\kern0pt}\isafree{tApp}\ {\isacharparenleft}{\kern0pt}\isafree{tLam}\ \isavar{y}{\isacharparenright}{\kern0pt}\ \isavar{x}{\isacharparenright}{\kern0pt}\ {\isacharparenleft}{\kern0pt}\isafree{stO}\ {\isacharparenleft}{\kern0pt}\isaconst{case{\isacharunderscore}{\kern0pt}nat}\ \isavar{x}\ \isafree{sVr}{\isacharparenright}{\kern0pt}\ \isavar{y}{\isacharparenright}{\kern0pt}\ {\isacharparenleft}{\kern0pt}\isafree{stT}\ {\isacharparenleft}{\kern0pt}\isaconst{case{\isacharunderscore}{\kern0pt}nat}\ \isavar{x}\ \isafree{sVr}{\isacharparenright}{\kern0pt}\ \isavar{Y}{\isacharparenright}{\kern0pt}}%
}%
\SNIP{Hybrids-Paper-Statements:context:gms-xpiG-0}{%
\isakeywordONE{context}\isamarkupfalse%
\ gms{\isacharunderscore}{\kern0pt}xpiG%
}%
\SNIP{Hybrids-Paper-Statements:thm:gms-g-appE-0}{%
\isakeywordONE{thm}\isamarkupfalse%
\ gms{\isacharunderscore}{\kern0pt}g{\isacharunderscore}{\kern0pt}appE%
\isanewline%
}%
\SNIP{Hybrids-Paper-Statements:thm:gms-g-appE-1}{%
\isa{{\isasymlbrakk}\isaconst{gms{\isacharunderscore}{\kern0pt}iTy}\ {\isacharparenleft}{\kern0pt}\isavar{A}\ {\isacharhash}{\kern0pt}\ \isavar{{\isasymGamma}}{\isacharparenright}{\kern0pt}\ \isavar{B}{\isacharsemicolon}{\kern0pt}\ \isaconst{gms{\isacharunderscore}{\kern0pt}iEl}\ \isavar{{\isasymGamma}}\ \isavar{f}\ {\isacharparenleft}{\kern0pt}\isafree{jPi}\ \isavar{A}\ \isavar{B}{\isacharparenright}{\kern0pt}{\isacharsemicolon}{\kern0pt}\ \isaconst{gms{\isacharunderscore}{\kern0pt}iEl}\ \isavar{{\isasymGamma}}\ \isavar{a}\ \isavar{A}{\isasymrbrakk}\ {\isasymLongrightarrow}\ \isaconst{gms{\isacharunderscore}{\kern0pt}iEl}\ \isavar{{\isasymGamma}}\ {\isacharparenleft}{\kern0pt}\isafree{jApp}\ \isavar{f}\ \isavar{a}{\isacharparenright}{\kern0pt}\ {\isacharparenleft}{\kern0pt}\isafree{jiT}\ \isavar{a}\ \isavar{B}{\isacharparenright}{\kern0pt}}%
}%
\SNIP{Hybrids-Paper-Statements:thm:gms-g-appEq-0}{%
\isakeywordONE{thm}\isamarkupfalse%
\ gms{\isacharunderscore}{\kern0pt}g{\isacharunderscore}{\kern0pt}appEq%
\isanewline%
}%
\SNIP{Hybrids-Paper-Statements:thm:gms-g-appEq-1}{%
\isa{{\isasymlbrakk}\isaconst{gms{\isacharunderscore}{\kern0pt}iTy}\ {\isacharparenleft}{\kern0pt}\isavar{A}\ {\isacharhash}{\kern0pt}\ \isavar{{\isasymGamma}}{\isacharparenright}{\kern0pt}\ \isavar{B}{\isacharsemicolon}{\kern0pt}\ \isaconst{gms{\isacharunderscore}{\kern0pt}iElEq}\ \isavar{{\isasymGamma}}\ \isavar{f}\ \isavar{f{\isacharprime}{\kern0pt}}\ {\isacharparenleft}{\kern0pt}\isafree{jPi}\ \isavar{A}\ \isavar{B}{\isacharparenright}{\kern0pt}{\isacharsemicolon}{\kern0pt}\ \isaconst{gms{\isacharunderscore}{\kern0pt}iElEq}\ \isavar{{\isasymGamma}}\ \isavar{a}\ \isavar{a{\isacharprime}{\kern0pt}}\ \isavar{A}{\isasymrbrakk}\ {\isasymLongrightarrow}\ \isaconst{gms{\isacharunderscore}{\kern0pt}iElEq}\ \isavar{{\isasymGamma}}\ {\isacharparenleft}{\kern0pt}\isafree{jApp}\ \isavar{f}\ \isavar{a}{\isacharparenright}{\kern0pt}\ {\isacharparenleft}{\kern0pt}\isafree{jApp}\ \isavar{f{\isacharprime}{\kern0pt}}\ \isavar{a{\isacharprime}{\kern0pt}}{\isacharparenright}{\kern0pt}\ {\isacharparenleft}{\kern0pt}\isafree{jiT}\ \isavar{a}\ \isavar{B}{\isacharparenright}{\kern0pt}}%
}%
\SNIP{Hybrids-Paper-Statements:thm:xg-j-adm-0}{%
\isakeywordONE{thm}\isamarkupfalse%
\ xg{\isacharunderscore}{\kern0pt}j{\isacharunderscore}{\kern0pt}adm%
\isanewline%
}%
\SNIP{Hybrids-Paper-Statements:thm:xg-j-adm-1}{%
\isa{\isafree{jAdm}\ \isavar{A}\ {\isasymLongrightarrow}\ \isafree{tAdm}\ {\isacharparenleft}{\kern0pt}\isafree{stT}\ \isavar{{\isasymtau}}\ {\isacharparenleft}{\kern0pt}\isafree{eT}\ \isavar{A}{\isacharparenright}{\kern0pt}{\isacharparenright}{\kern0pt}}%
}%
\SNIP{Hybrids-Paper-Statements:context:gmt-ufall-0}{%
\isakeywordONE{context}\isamarkupfalse%
\ gmt{\isacharunderscore}{\kern0pt}ufall%
}%
\SNIP{Hybrids-Paper-Statements:thm:gmt-01-base-0}{%
\isakeywordONE{thm}\isamarkupfalse%
\ gmt{\isacharunderscore}{\kern0pt}{\isadigit{0}}{\isadigit{1}}{\isacharunderscore}{\kern0pt}base%
\isanewline%
}%
\SNIP{Hybrids-Paper-Statements:thm:gmt-01-base-1}{%
\isa{{\isasymlbrakk}\isaconst{gmt{\isacharunderscore}{\kern0pt}der}\ \isafree{nb}\ {\isacharparenleft}{\kern0pt}\isaconst{gmtJElEq}\ {\isacharbrackleft}{\kern0pt}{\isacharbrackright}{\kern0pt}\ \isaconst{gmtZero}\ {\isacharparenleft}{\kern0pt}\isaconst{gmtSuc}\ \isaconst{gmtZero}{\isacharparenright}{\kern0pt}\ \isaconst{gmtNat}{\isacharparenright}{\kern0pt}{\isacharsemicolon}{\kern0pt}\ \isaconst{wfcW}\ \isafree{W}\ \isafree{gBase}{\isasymrbrakk}\ {\isasymLongrightarrow}\ \isafree{gBase}\ {\isasymturnstile}\ \isafree{sEq}\ \isafree{gZero}\ {\isacharparenleft}{\kern0pt}\isafree{gSuc}\ \isafree{gZero}{\isacharparenright}{\kern0pt}}%
}%
\SNIP{Hybrids-Paper-Statements:thm:gmt-interp-0}{%
\isakeywordONE{thm}\isamarkupfalse%
\ gmt{\isacharunderscore}{\kern0pt}interp%
\isanewline%
}%
\SNIP{Hybrids-Paper-Statements:thm:gmt-interp-1}{%
\isa{\isaconst{gmt{\isacharunderscore}{\kern0pt}derF}\ \isafree{nb}\ \isavar{F}\ \isavar{J}\ {\isasymLongrightarrow}\ \isaconst{gmtUF{\isachardot}{\kern0pt}gmt{\isacharunderscore}{\kern0pt}holds}\ \isavar{J}}%
}%
\SNIP{Hybrids-Paper-Statements:context:gmt-fu-0}{%
\isakeywordONE{context}\isamarkupfalse%
\ gmt{\isacharunderscore}{\kern0pt}fu%
}%
\SNIP{Hybrids-Paper-Statements:thm:gmt-a-cum-0}{%
\isakeywordONE{thm}\isamarkupfalse%
\ gmt{\isacharunderscore}{\kern0pt}a{\isacharunderscore}{\kern0pt}cum%
\isanewline%
}%
\SNIP{Hybrids-Paper-Statements:thm:gmt-a-cum-1}{%
\isa{{\isasymlbrakk}\isavar{l{\isacharprime}{\kern0pt}}\ {\isacharless}{\kern0pt}\ \isavar{l}{\isacharsemicolon}{\kern0pt}\ \isaconst{enat}\ \isavar{l}\ {\isacharless}{\kern0pt}\ \isafree{nb}{\isacharsemicolon}{\kern0pt}\ \isaconst{wfcW}\ \isafree{W}\ \isavar{{\isasymDelta}}{\isacharsemicolon}{\kern0pt}\ {\isasymAnd}\isabound{{\isasymphi}}{\isachardot}{\kern0pt}\ \isafree{gBase}\ {\isasymturnstile}\ \isabound{{\isasymphi}}\ {\isasymLongrightarrow}\ \isavar{{\isasymDelta}}\ {\isasymturnstile}\ \isabound{{\isasymphi}}{\isacharsemicolon}{\kern0pt}\ \isavar{{\isasymDelta}}\ {\isasymturnstile}\ \isafree{sMem}\ \isavar{a}\ {\isacharparenleft}{\kern0pt}\isafree{gUk}\ \isavar{l{\isacharprime}{\kern0pt}}\ \isafree{gU}{\isacharparenright}{\kern0pt}{\isasymrbrakk}\ {\isasymLongrightarrow}\ \isavar{{\isasymDelta}}\ {\isasymturnstile}\ \isafree{sMem}\ \isavar{a}\ {\isacharparenleft}{\kern0pt}\isafree{gUk}\ \isavar{l}\ \isafree{gU}{\isacharparenright}{\kern0pt}}%
}%
\SNIP{Hybrids-Paper-Statements:thm:gmt-a-mem-0}{%
\isakeywordONE{thm}\isamarkupfalse%
\ gmt{\isacharunderscore}{\kern0pt}a{\isacharunderscore}{\kern0pt}mem%
\isanewline%
}%
\SNIP{Hybrids-Paper-Statements:thm:gmt-a-mem-1}{%
\isa{{\isasymlbrakk}\isavar{l{\isacharprime}{\kern0pt}}\ {\isacharless}{\kern0pt}\ \isavar{l}{\isacharsemicolon}{\kern0pt}\ \isaconst{enat}\ \isavar{l}\ {\isacharless}{\kern0pt}\ \isafree{nb}{\isacharsemicolon}{\kern0pt}\ \isaconst{wfcW}\ \isafree{W}\ \isavar{{\isasymDelta}}{\isacharsemicolon}{\kern0pt}\ {\isasymAnd}\isabound{{\isasymphi}}{\isachardot}{\kern0pt}\ \isafree{gBase}\ {\isasymturnstile}\ \isabound{{\isasymphi}}\ {\isasymLongrightarrow}\ \isavar{{\isasymDelta}}\ {\isasymturnstile}\ \isabound{{\isasymphi}}{\isasymrbrakk}\ {\isasymLongrightarrow}\ \isavar{{\isasymDelta}}\ {\isasymturnstile}\ \isafree{sMem}\ {\isacharparenleft}{\kern0pt}\isafree{gUk}\ \isavar{l{\isacharprime}{\kern0pt}}\ \isafree{gU}{\isacharparenright}{\kern0pt}\ {\isacharparenleft}{\kern0pt}\isafree{gUk}\ \isavar{l}\ \isafree{gU}{\isacharparenright}{\kern0pt}}%
}%
\SNIP{Hybrids-Paper-Statements:context:gmt-ufall-fin-0}{%
\isakeywordONE{context}\isamarkupfalse%
\ gmt{\isacharunderscore}{\kern0pt}ufall{\isacharunderscore}{\kern0pt}fin%
}%
\SNIP{Hybrids-Paper-Statements:thm:gmt-fin0-base-0}{%
\isakeywordONE{thm}\isamarkupfalse%
\ gmt{\isacharunderscore}{\kern0pt}fin{\isadigit{0}}{\isacharunderscore}{\kern0pt}base%
\isanewline%
}%
\SNIP{Hybrids-Paper-Statements:thm:gmt-fin0-base-1}{%
\isa{{\isasymlbrakk}\isaconst{gmt{\isacharunderscore}{\kern0pt}der{\isacharunderscore}{\kern0pt}fin}\ \isafree{nb}\ {\isacharparenleft}{\kern0pt}\isaconst{gmtJEl}\ {\isacharbrackleft}{\kern0pt}{\isacharbrackright}{\kern0pt}\ \isavar{c}\ {\isacharparenleft}{\kern0pt}\isaconst{gmtFin}\ {\isadigit{0}}{\isacharparenright}{\kern0pt}{\isacharparenright}{\kern0pt}{\isacharsemicolon}{\kern0pt}\ \isaconst{wfcW}\ \isafree{W}\ \isafree{gBase}{\isasymrbrakk}\ {\isasymLongrightarrow}\ {\isasymexists}\isabound{t}{\isachardot}{\kern0pt}\ \isafree{gBase}\ {\isasymturnstile}\ \isafree{sMem}\ \isabound{t}\ {\isacharparenleft}{\kern0pt}\isafree{gFin}\ {\isadigit{0}}{\isacharparenright}{\kern0pt}}%
}%
\SNIP{Hybrids-Paper-Statements:context:gzw-foundA-0}{%
\isakeywordONE{context}\isamarkupfalse%
\ gzw{\isacharunderscore}{\kern0pt}foundA%
}%
\SNIP{Hybrids-Paper-Statements:thm:gmt-no-self-mem-0}{%
\isakeywordONE{thm}\isamarkupfalse%
\ gmt{\isacharunderscore}{\kern0pt}no{\isacharunderscore}{\kern0pt}self{\isacharunderscore}{\kern0pt}mem%
\isanewline%
}%
\SNIP{Hybrids-Paper-Statements:thm:gmt-no-self-mem-1}{%
\isa{{\isasymnot}\ \isafree{mem}\ \isavar{x}\ \isavar{x}}%
}%
\SNIP{Hybrids-Paper-Statements:context:gmt-otow-0}{%
\isakeywordONE{context}\isamarkupfalse%
\ gmt{\isacharunderscore}{\kern0pt}otow%
}%
\SNIP{Hybrids-Paper-Statements:thm:gmt-open-absurd-0}{%
\isakeywordONE{thm}\isamarkupfalse%
\ gmt{\isacharunderscore}{\kern0pt}open{\isacharunderscore}{\kern0pt}absurd%
\isanewline%
}%
\SNIP{Hybrids-Paper-Statements:thm:gmt-open-absurd-1}{%
\isa{{\isasymlbrakk}\isaconst{gmt{\isacharunderscore}{\kern0pt}der}\ {\isacharparenleft}{\kern0pt}\isaconst{enat}\ \isafree{n}{\isacharparenright}{\kern0pt}\ {\isacharparenleft}{\kern0pt}\isaconst{gmtJEl}\ {\isacharbrackleft}{\kern0pt}{\isacharbrackright}{\kern0pt}\ \isavar{c}\ {\isacharparenleft}{\kern0pt}\isaconst{gmtFin}\ {\isadigit{0}}{\isacharparenright}{\kern0pt}{\isacharparenright}{\kern0pt}{\isacharsemicolon}{\kern0pt}\ \isafree{W}\ \isavar{G}{\isasymrbrakk}\ {\isasymLongrightarrow}\ \isafree{{\isasymDelta}{\isadigit{0}}}\ {\isasymturnstile}\ \isavar{G}\isasep\isanewline%
}%
\SNIP{Hybrids-Paper-Statements:thm:gmt-open-absurd-2}{%
{\isasymlbrakk}\isaconst{gmt{\isacharunderscore}{\kern0pt}der}\ {\isacharparenleft}{\kern0pt}\isaconst{enat}\ \isafree{n}{\isacharparenright}{\kern0pt}\ {\isacharparenleft}{\kern0pt}\isaconst{gmtJElEq}\ {\isacharbrackleft}{\kern0pt}{\isacharbrackright}{\kern0pt}\ \isaconst{gmtZero}\ {\isacharparenleft}{\kern0pt}\isaconst{gmtSuc}\ \isaconst{gmtZero}{\isacharparenright}{\kern0pt}\ \isaconst{gmtNat}{\isacharparenright}{\kern0pt}{\isacharsemicolon}{\kern0pt}\ \isafree{W}\ \isavar{G}{\isasymrbrakk}\ {\isasymLongrightarrow}\ \isafree{{\isasymDelta}{\isadigit{0}}}\ {\isasymturnstile}\ \isavar{G}}%
}%
\SNIP{Hybrids-Paper-Statements:context:gmt-otowF-0}{%
\isakeywordONE{context}\isamarkupfalse%
\ gmt{\isacharunderscore}{\kern0pt}otowF%
}%
\SNIP{Hybrids-Paper-Statements:thm:gmt-ot-a-cum-0}{%
\isakeywordONE{thm}\isamarkupfalse%
\ gmt{\isacharunderscore}{\kern0pt}ot{\isacharunderscore}{\kern0pt}a{\isacharunderscore}{\kern0pt}cum%
\isanewline%
}%
\SNIP{Hybrids-Paper-Statements:thm:gmt-ot-a-cum-1}{%
\isa{{\isasymlbrakk}\isavar{l{\isacharprime}{\kern0pt}}\ {\isacharless}{\kern0pt}\ \isavar{l}{\isacharsemicolon}{\kern0pt}\ \isaconst{enat}\ \isavar{l}\ {\isacharless}{\kern0pt}\ \isaconst{enat}\ \isafree{n}{\isacharsemicolon}{\kern0pt}\ \isaconst{wfcW}\ \isafree{W}\ \isavar{{\isasymDelta}}{\isacharsemicolon}{\kern0pt}\ {\isasymAnd}\isabound{{\isasymphi}}{\isachardot}{\kern0pt}\ \isafree{{\isasymDelta}{\isadigit{0}}}\ {\isasymturnstile}\ \isabound{{\isasymphi}}\ {\isasymLongrightarrow}\ \isavar{{\isasymDelta}}\ {\isasymturnstile}\ \isabound{{\isasymphi}}{\isacharsemicolon}{\kern0pt}\ \isavar{{\isasymDelta}}\ {\isasymturnstile}\ \isafree{sMem}\ \isavar{a}\ {\isacharparenleft}{\kern0pt}\isaconst{gmt{\isacharunderscore}{\kern0pt}prj}\ \isavar{l{\isacharprime}{\kern0pt}}\ \isaconst{gmt{\isacharunderscore}{\kern0pt}oU}{\isacharparenright}{\kern0pt}{\isasymrbrakk}\ {\isasymLongrightarrow}\ \isavar{{\isasymDelta}}\ {\isasymturnstile}\ \isafree{sMem}\ \isavar{a}\ {\isacharparenleft}{\kern0pt}\isaconst{gmt{\isacharunderscore}{\kern0pt}prj}\ \isavar{l}\ \isaconst{gmt{\isacharunderscore}{\kern0pt}oU}{\isacharparenright}{\kern0pt}}%
}%
\SNIP{Hybrids-Paper-Statements:thm:gmt-ot-a-mem-0}{%
\isakeywordONE{thm}\isamarkupfalse%
\ gmt{\isacharunderscore}{\kern0pt}ot{\isacharunderscore}{\kern0pt}a{\isacharunderscore}{\kern0pt}mem%
\isanewline%
}%
\SNIP{Hybrids-Paper-Statements:thm:gmt-ot-a-mem-1}{%
\isa{{\isasymlbrakk}\isavar{j}\ {\isacharless}{\kern0pt}\ \isavar{k}{\isacharsemicolon}{\kern0pt}\ \isaconst{enat}\ \isavar{k}\ {\isacharless}{\kern0pt}\ \isaconst{enat}\ \isafree{n}{\isacharsemicolon}{\kern0pt}\ \isaconst{wfcW}\ \isafree{W}\ \isavar{{\isasymDelta}}{\isacharsemicolon}{\kern0pt}\ {\isasymAnd}\isabound{{\isasymphi}}{\isachardot}{\kern0pt}\ \isafree{{\isasymDelta}{\isadigit{0}}}\ {\isasymturnstile}\ \isabound{{\isasymphi}}\ {\isasymLongrightarrow}\ \isavar{{\isasymDelta}}\ {\isasymturnstile}\ \isabound{{\isasymphi}}{\isasymrbrakk}\ {\isasymLongrightarrow}\ \isavar{{\isasymDelta}}\ {\isasymturnstile}\ \isafree{sMem}\ {\isacharparenleft}{\kern0pt}\isaconst{gmt{\isacharunderscore}{\kern0pt}prj}\ \isavar{j}\ \isaconst{gmt{\isacharunderscore}{\kern0pt}oU}{\isacharparenright}{\kern0pt}\ {\isacharparenleft}{\kern0pt}\isaconst{gmt{\isacharunderscore}{\kern0pt}prj}\ \isavar{k}\ \isaconst{gmt{\isacharunderscore}{\kern0pt}oU}{\isacharparenright}{\kern0pt}}%
}%
\SNIP{Hybrids-Paper-Statements:thm:gmt-ot-eq-0}{%
\isakeywordONE{thm}\isamarkupfalse%
\ gmt{\isacharunderscore}{\kern0pt}ot{\isacharunderscore}{\kern0pt}eq%
\isanewline%
}%
\SNIP{Hybrids-Paper-Statements:thm:gmt-ot-eq-1}{%
\isa{{\isasymlbrakk}\isavar{k}\ {\isacharless}{\kern0pt}\ \isafree{n}{\isacharsemicolon}{\kern0pt}\ \isaconst{wfcW}\ \isafree{W}\ \isavar{{\isasymDelta}}{\isacharsemicolon}{\kern0pt}\ {\isasymAnd}\isabound{{\isasymphi}}{\isachardot}{\kern0pt}\ \isafree{{\isasymDelta}{\isadigit{0}}}\ {\isasymturnstile}\ \isabound{{\isasymphi}}\ {\isasymLongrightarrow}\ \isavar{{\isasymDelta}}\ {\isasymturnstile}\ \isabound{{\isasymphi}}{\isasymrbrakk}\ {\isasymLongrightarrow}\ \isavar{{\isasymDelta}}\ {\isasymturnstile}\ \isafree{sEq}\ {\isacharparenleft}{\kern0pt}\isaconst{gmt{\isacharunderscore}{\kern0pt}prj}\ \isavar{k}\ \isaconst{gmt{\isacharunderscore}{\kern0pt}oU}{\isacharparenright}{\kern0pt}\ {\isacharparenleft}{\kern0pt}\isafree{Ub}\ \isavar{k}{\isacharparenright}{\kern0pt}}%
}%
\SNIP{Hybrids-Paper-Statements:context:gmt-rules-0}{%
\isakeywordONE{context}\isamarkupfalse%
\ gmt{\isacharunderscore}{\kern0pt}rules%
}%
\SNIP{Hybrids-Paper-Statements:thm:gmt-sound-0}{%
\isakeywordONE{thm}\isamarkupfalse%
\ gmt{\isacharunderscore}{\kern0pt}sound%
\isanewline%
}%
\SNIP{Hybrids-Paper-Statements:thm:gmt-sound-1}{%
\isa{\isaconst{gmt{\isacharunderscore}{\kern0pt}derF}\ \isafree{nb}\ \isavar{F}\ \isavar{J}\ {\isasymLongrightarrow}\ \isaconst{gmt{\isacharunderscore}{\kern0pt}holds}\ \isavar{J}}%
}%
\SNIP{Hybrids-Paper-Statements:context:gpg-rimp-core-0}{%
\isakeywordONE{context}\isamarkupfalse%
\ gpg{\isacharunderscore}{\kern0pt}rimp{\isacharunderscore}{\kern0pt}core%
}%
\SNIP{Hybrids-Paper-Statements:thm:gpg-cstep1-0}{%
\isakeywordONE{thm}\isamarkupfalse%
\ gpg{\isacharunderscore}{\kern0pt}cstep{\isadigit{1}}%
\isanewline%
}%
\SNIP{Hybrids-Paper-Statements:thm:gpg-cstep1-1}{%
\isa{\isaconst{hstep}\ \isaconst{gpg{\isacharunderscore}{\kern0pt}cfix}\ {\isacharparenleft}{\kern0pt}{\isacharparenleft}{\kern0pt}\isactrlbold {\isasymlambda}\isafree{imp{\isadigit{2}}}\ \isactrlbold v\isactrlsub {\isadigit{0}}\ {\isacharparenleft}{\kern0pt}{\isasymupharpoonleft}{\isacharparenleft}{\kern0pt}\isactrlbold {\isadigit{0}}\ \isactrlbold {\isacharequal}{\kern0pt}\ \isactrlbold {\isadigit{1}}{\isacharparenright}{\kern0pt}{\isacharparenright}{\kern0pt}{\isacharparenright}{\kern0pt}\ \isactrlbold {\isasymcdot}\ \isaconst{gpg{\isacharunderscore}{\kern0pt}cfix}{\isacharparenright}{\kern0pt}}%
}%
\SNIP{Hybrids-Paper-Statements:thm:gpg-cstep2-0}{%
\isakeywordONE{thm}\isamarkupfalse%
\ gpg{\isacharunderscore}{\kern0pt}cstep{\isadigit{2}}%
\isanewline%
}%
\SNIP{Hybrids-Paper-Statements:thm:gpg-cstep2-1}{%
\isa{\isaconst{hstep}\ {\isacharparenleft}{\kern0pt}{\isacharparenleft}{\kern0pt}\isactrlbold {\isasymlambda}\isafree{imp{\isadigit{2}}}\ \isactrlbold v\isactrlsub {\isadigit{0}}\ {\isacharparenleft}{\kern0pt}{\isasymupharpoonleft}{\isacharparenleft}{\kern0pt}\isactrlbold {\isadigit{0}}\ \isactrlbold {\isacharequal}{\kern0pt}\ \isactrlbold {\isadigit{1}}{\isacharparenright}{\kern0pt}{\isacharparenright}{\kern0pt}{\isacharparenright}{\kern0pt}\ \isactrlbold {\isasymcdot}\ \isaconst{gpg{\isacharunderscore}{\kern0pt}cfix}{\isacharparenright}{\kern0pt}\ {\isacharparenleft}{\kern0pt}\isafree{imp{\isadigit{2}}}\ \isaconst{gpg{\isacharunderscore}{\kern0pt}cfix}\ {\isacharparenleft}{\kern0pt}\isactrlbold {\isadigit{0}}\ \isactrlbold {\isacharequal}{\kern0pt}\ \isactrlbold {\isadigit{1}}{\isacharparenright}{\kern0pt}{\isacharparenright}{\kern0pt}}%
}%
\SNIP{Hybrids-Paper-Statements:context:gsem-gfix-0}{%
\isakeywordONE{context}\isamarkupfalse%
\ gsem{\isacharunderscore}{\kern0pt}gfix%
}%
\SNIP{Hybrids-Paper-Statements:thm:gfix-step-gowsjt-0}{%
\isakeywordONE{thm}\isamarkupfalse%
\ gfix{\isacharunderscore}{\kern0pt}step{\isacharunderscore}{\kern0pt}gowsjt%
\isanewline%
}%
\SNIP{Hybrids-Paper-Statements:thm:gfix-step-gowsjt-1}{%
\isa{{\isasymlbrakk}\isaconst{gfixStep}\ \isavar{P}\ \isavar{H}\ \isavar{c}{\isacharsemicolon}{\kern0pt}\ \isaconst{gS{\isachardot}{\kern0pt}valid}\ \isavar{P}{\isacharsemicolon}{\kern0pt}\ {\isasymAnd}\isabound{H{\isacharprime}{\kern0pt}}\ \isabound{c{\isacharprime}{\kern0pt}}{\isachardot}{\kern0pt}\ {\isasymlbrakk}\isavar{P}\ {\isasymC}{\isasymlbrakk}\isabound{H{\isacharprime}{\kern0pt}}\ {\isasymturnstile}\ \isabound{c{\isacharprime}{\kern0pt}}{\isasymrbrakk}{\isacharsemicolon}{\kern0pt}\ \isaconst{wfc}\ \isabound{H{\isacharprime}{\kern0pt}}{\isasymrbrakk}\ {\isasymLongrightarrow}\ \isaconst{gowsjt}\ \isabound{H{\isacharprime}{\kern0pt}}\ \isabound{c{\isacharprime}{\kern0pt}}{\isacharsemicolon}{\kern0pt}\ \isaconst{wfc}\ \isavar{H}{\isasymrbrakk}\ {\isasymLongrightarrow}\ \isaconst{gowsjt}\ \isavar{H}\ \isavar{c}}%
}%
\SNIP{Hybrids-Paper-Statements:context:gtg-pibCh+2-0}{%
\isakeywordONE{context}\isamarkupfalse%
\ gtg{\isacharunderscore}{\kern0pt}pibCh%
}%
\SNIP{Hybrids-Paper-Statements:thm:gtg-ac-CU-0}{%
\isakeywordONE{thm}\isamarkupfalse%
\ gtg{\isacharunderscore}{\kern0pt}ac{\isacharunderscore}{\kern0pt}CU%
\isanewline%
}%
\SNIP{Hybrids-Paper-Statements:thm:gtg-ac-CU-1}{%
\isa{{\isasymlbrakk}\isaconst{wfcW}\ \isafree{W}\ \isavar{{\isasymDelta}}{\isacharsemicolon}{\kern0pt}\ \isavar{{\isasymDelta}}\ {\isasymturnstile}\ \isafree{sS}\ \isavar{U}{\isacharsemicolon}{\kern0pt}\ \isavar{{\isasymDelta}}\ {\isasymturnstile}\ \isaconst{gml{\isacharunderscore}{\kern0pt}Univ{\isadigit{0}}}\ \isavar{U}{\isacharsemicolon}{\kern0pt}\ \isavar{{\isasymDelta}}\ {\isasymturnstile}\ \isafree{sS}\ \isavar{F}{\isacharsemicolon}{\kern0pt}\ \isavar{{\isasymDelta}}\ {\isasymturnstile}\ \isafree{sMem}\ \isavar{F}\ \isavar{U}{\isacharsemicolon}{\kern0pt}\ \isavar{{\isasymDelta}}\ {\isasymturnstile}\ \isaconst{gzms}\ {\isacharbrackleft}{\kern0pt}\isavar{F}{\isacharbrackright}{\kern0pt}\ {\isasymdownharpoonleft}\ \isaconst{gzacH{\isadigit{1}}}{\isasymrbrakk}\ {\isasymLongrightarrow}\ \isavar{{\isasymDelta}}\ {\isasymturnstile}\ \isafree{sMem}\ {\isacharparenleft}{\kern0pt}\isafree{sRep}\ \isavar{F}\ \isaconst{gzacF}{\isacharparenright}{\kern0pt}\ \isavar{U}}%
}%
\SNIP{Hybrids-Paper-Statements:thm:gtg-ac-concl-R-0}{%
\isakeywordONE{thm}\isamarkupfalse%
\ gtg{\isacharunderscore}{\kern0pt}ac{\isacharunderscore}{\kern0pt}concl{\isacharunderscore}{\kern0pt}R%
\isanewline%
}%
\SNIP{Hybrids-Paper-Statements:thm:gtg-ac-concl-R-1}{%
\isa{{\isasymlbrakk}\isaconst{wfcW}\ \isafree{W}\ \isavar{{\isasymDelta}}{\isacharsemicolon}{\kern0pt}\ {\isasymAnd}\isabound{i}{\isachardot}{\kern0pt}\ \isavar{{\isasymDelta}}\ {\isasymturnstile}\ \isafree{sS}\ {\isacharparenleft}{\kern0pt}\isavar{{\isasymsigma}}\ \isabound{i}{\isacharparenright}{\kern0pt}{\isacharsemicolon}{\kern0pt}\ \isavar{{\isasymsigma}}\ \isavar{K}\ {\isacharequal}{\kern0pt}\ \isavar{U}{\isacharsemicolon}{\kern0pt}\ \isavar{{\isasymDelta}}\ {\isasymturnstile}\ \isaconst{gml{\isacharunderscore}{\kern0pt}Univ{\isadigit{0}}}\ \isavar{U}{\isacharsemicolon}{\kern0pt}\ \isavar{{\isasymDelta}}\ {\isasymturnstile}\ \isafree{sS}\ \isavar{F}{\isacharsemicolon}{\kern0pt}\ \isavar{{\isasymDelta}}\ {\isasymturnstile}\ \isafree{sMem}\ \isavar{F}\ \isavar{U}{\isacharsemicolon}{\kern0pt}\ \isavar{{\isasymDelta}}\ {\isasymturnstile}\ \isaconst{gzms}\ {\isacharbrackleft}{\kern0pt}\isavar{F}{\isacharbrackright}{\kern0pt}\ {\isasymdownharpoonleft}\ \isaconst{gzacH{\isadigit{1}}}{\isacharsemicolon}{\kern0pt}\ \isavar{{\isasymDelta}}\ {\isasymturnstile}\ \isaconst{gzms}\ {\isacharbrackleft}{\kern0pt}\isavar{F}{\isacharbrackright}{\kern0pt}\ {\isasymdownharpoonleft}\ \isaconst{gzacH{\isadigit{2}}}{\isasymrbrakk}\ {\isasymLongrightarrow}\ \isavar{{\isasymDelta}}\ {\isasymturnstile}\ \isaconst{gtg{\isacharunderscore}{\kern0pt}R}\ {\isacharparenleft}{\kern0pt}\isaconst{Suc}\ \isavar{K}{\isacharparenright}{\kern0pt}\ {\isacharparenleft}{\kern0pt}\isaconst{case{\isacharunderscore}{\kern0pt}nat}\ \isavar{F}\ \isavar{{\isasymsigma}}{\isacharparenright}{\kern0pt}\ \isaconst{gtg{\isacharunderscore}{\kern0pt}acC}}%
}%
\SNIP{Hybrids-Paper-Statements:thm:gtg-ac-h1-0}{%
\isakeywordONE{thm}\isamarkupfalse%
\ gtg{\isacharunderscore}{\kern0pt}ac{\isacharunderscore}{\kern0pt}h{\isadigit{1}}%
\isanewline%
}%
\SNIP{Hybrids-Paper-Statements:thm:gtg-ac-h1-1}{%
\isa{{\isasymlbrakk}\isaconst{wfcW}\ \isafree{W}\ \isavar{{\isasymDelta}}{\isacharsemicolon}{\kern0pt}\ {\isasymAnd}\isabound{i}{\isachardot}{\kern0pt}\ \isavar{{\isasymDelta}}\ {\isasymturnstile}\ \isafree{sS}\ {\isacharparenleft}{\kern0pt}\isavar{{\isasymsigma}}\ \isabound{i}{\isacharparenright}{\kern0pt}{\isacharsemicolon}{\kern0pt}\ \isavar{{\isasymsigma}}\ \isavar{K}\ {\isacharequal}{\kern0pt}\ \isavar{U}{\isacharsemicolon}{\kern0pt}\ \isavar{{\isasymDelta}}\ {\isasymturnstile}\ \isaconst{gml{\isacharunderscore}{\kern0pt}Univ{\isadigit{0}}}\ \isavar{U}{\isacharsemicolon}{\kern0pt}\ \isavar{{\isasymDelta}}\ {\isasymturnstile}\ \isafree{sS}\ \isavar{F}{\isacharsemicolon}{\kern0pt}\ \isavar{{\isasymDelta}}\ {\isasymturnstile}\ \isafree{sMem}\ \isavar{F}\ \isavar{U}{\isacharsemicolon}{\kern0pt}\ \isavar{{\isasymDelta}}\ {\isasymturnstile}\ \isaconst{gtg{\isacharunderscore}{\kern0pt}R}\ {\isacharparenleft}{\kern0pt}\isaconst{Suc}\ \isavar{K}{\isacharparenright}{\kern0pt}\ {\isacharparenleft}{\kern0pt}\isaconst{case{\isacharunderscore}{\kern0pt}nat}\ \isavar{F}\ \isavar{{\isasymsigma}}{\isacharparenright}{\kern0pt}\ \isaconst{gtg{\isacharunderscore}{\kern0pt}acA{\isadigit{1}}}{\isasymrbrakk}\ {\isasymLongrightarrow}\ \isavar{{\isasymDelta}}\ {\isasymturnstile}\ \isaconst{gzms}\ {\isacharbrackleft}{\kern0pt}\isavar{F}{\isacharbrackright}{\kern0pt}\ {\isasymdownharpoonleft}\ \isaconst{gzacH{\isadigit{1}}}}%
}%
\SNIP{Hybrids-Paper-Statements:thm:gtg-ac-h2-0}{%
\isakeywordONE{thm}\isamarkupfalse%
\ gtg{\isacharunderscore}{\kern0pt}ac{\isacharunderscore}{\kern0pt}h{\isadigit{2}}%
\isanewline%
}%
\SNIP{Hybrids-Paper-Statements:thm:gtg-ac-h2-1}{%
\isa{{\isasymlbrakk}\isaconst{wfcW}\ \isafree{W}\ \isavar{{\isasymDelta}}{\isacharsemicolon}{\kern0pt}\ {\isasymAnd}\isabound{i}{\isachardot}{\kern0pt}\ \isavar{{\isasymDelta}}\ {\isasymturnstile}\ \isafree{sS}\ {\isacharparenleft}{\kern0pt}\isavar{{\isasymsigma}}\ \isabound{i}{\isacharparenright}{\kern0pt}{\isacharsemicolon}{\kern0pt}\ \isavar{{\isasymsigma}}\ \isavar{K}\ {\isacharequal}{\kern0pt}\ \isavar{U}{\isacharsemicolon}{\kern0pt}\ \isavar{{\isasymDelta}}\ {\isasymturnstile}\ \isaconst{gml{\isacharunderscore}{\kern0pt}Univ{\isadigit{0}}}\ \isavar{U}{\isacharsemicolon}{\kern0pt}\ \isavar{{\isasymDelta}}\ {\isasymturnstile}\ \isafree{sS}\ \isavar{F}{\isacharsemicolon}{\kern0pt}\ \isavar{{\isasymDelta}}\ {\isasymturnstile}\ \isafree{sMem}\ \isavar{F}\ \isavar{U}{\isacharsemicolon}{\kern0pt}\ \isavar{{\isasymDelta}}\ {\isasymturnstile}\ \isaconst{gtg{\isacharunderscore}{\kern0pt}R}\ {\isacharparenleft}{\kern0pt}\isaconst{Suc}\ \isavar{K}{\isacharparenright}{\kern0pt}\ {\isacharparenleft}{\kern0pt}\isaconst{case{\isacharunderscore}{\kern0pt}nat}\ \isavar{F}\ \isavar{{\isasymsigma}}{\isacharparenright}{\kern0pt}\ \isaconst{gtg{\isacharunderscore}{\kern0pt}acA{\isadigit{2}}}{\isasymrbrakk}\ {\isasymLongrightarrow}\ \isavar{{\isasymDelta}}\ {\isasymturnstile}\ \isaconst{gzms}\ {\isacharbrackleft}{\kern0pt}\isavar{F}{\isacharbrackright}{\kern0pt}\ {\isasymdownharpoonleft}\ \isaconst{gzacH{\isadigit{2}}}}%
}%
\SNIP{Hybrids-Paper-Statements:context:gtg-modelN+2-0}{%
\isakeywordONE{context}\isamarkupfalse%
\ gtg{\isacharunderscore}{\kern0pt}modelN%
}%
\SNIP{Hybrids-Paper-Statements:thm:gtg-arith-true-0}{%
\isakeywordONE{thm}\isamarkupfalse%
\ gtg{\isacharunderscore}{\kern0pt}arith{\isacharunderscore}{\kern0pt}true%
\isanewline%
}%
\SNIP{Hybrids-Paper-Statements:thm:gtg-arith-true-1}{%
\isa{{\isasymlbrakk}\isaconst{gzf{\isacharunderscore}{\kern0pt}evalO}\ \isafree{mem}\ \isafree{memp}\ \isafree{mpair}\ \isafree{muni}\ \isafree{mpow}\ \isafree{mrep}\ \isafree{msep}\ \isafree{momg}\ \isafree{mch}\ \isafree{gzh}\ \isafree{gzv}{\isacharsemicolon}{\kern0pt}\ \isaconst{gtg{\isacharunderscore}{\kern0pt}le}\ \isavar{lv}\ {\isacharparenleft}{\kern0pt}\isaconst{TwN}\ \isafree{n}{\isacharparenright}{\kern0pt}{\isacharsemicolon}{\kern0pt}\ \isaconst{gtg{\isacharunderscore}{\kern0pt}ent}\ \isavar{gp}\ \isavar{lv}\ {\isacharbraceleft}{\kern0pt}{\isacharbar}{\kern0pt}{\isacharbar}{\kern0pt}{\isacharbraceright}{\kern0pt}\ \isavar{c}{\isacharsemicolon}{\kern0pt}\ \isaconst{wft}\ \isavar{c}{\isacharsemicolon}{\kern0pt}\ \isaconst{Syntax{\isacharunderscore}{\kern0pt}Term{\isachardot}{\kern0pt}closed}\ \isavar{c}{\isasymrbrakk}\ {\isasymLongrightarrow}\ \isaconst{omv}\ \isavar{c}\ {\isasymlbrace}\isaconst{True}{\isasymrbrace}}%
}%
\SNIP{Hybrids-Paper-Statements:thm:gtg-ent-gzJW-0}{%
\isakeywordONE{thm}\isamarkupfalse%
\ gtg{\isacharunderscore}{\kern0pt}ent{\isacharunderscore}{\kern0pt}gzJW%
\isanewline%
}%
\SNIP{Hybrids-Paper-Statements:thm:gtg-ent-gzJW-1}{%
\isa{{\isasymlbrakk}\isaconst{gtg{\isacharunderscore}{\kern0pt}le}\ \isavar{lv}\ {\isacharparenleft}{\kern0pt}\isaconst{TwN}\ \isafree{n}{\isacharparenright}{\kern0pt}{\isacharsemicolon}{\kern0pt}\ \isaconst{gtg{\isacharunderscore}{\kern0pt}ent}\ \isavar{gp}\ \isavar{lv}\ \isavar{{\isasymGamma}}\ \isavar{c}{\isasymrbrakk}\ {\isasymLongrightarrow}\ \isaconst{gzJW}\ \isavar{{\isasymGamma}}\ \isavar{c}}%
}%
\SNIP{Hybrids-Paper-Statements:context:gzf-frm-0}{%
\isakeywordONE{context}\isamarkupfalse%
\ gzf{\isacharunderscore}{\kern0pt}frm%
}%
\SNIP{Hybrids-Paper-Statements:thm:gtg-chain-top-0}{%
\isakeywordONE{thm}\isamarkupfalse%
\ gtg{\isacharunderscore}{\kern0pt}chain{\isacharunderscore}{\kern0pt}top%
\isanewline%
}%
\SNIP{Hybrids-Paper-Statements:thm:gtg-chain-top-1}{%
\isa{\isaconst{gtg{\isacharunderscore}{\kern0pt}chain}\ \isafree{mem}\ {\isacharparenleft}{\kern0pt}\isaconst{Suc}\ {\isacharparenleft}{\kern0pt}\isaconst{Suc}\ \isavar{k}{\isacharparenright}{\kern0pt}{\isacharparenright}{\kern0pt}\ {\isasymLongrightarrow}\ {\isasymexists}\isabound{u}{\isachardot}{\kern0pt}\ \isaconst{gml{\isacharunderscore}{\kern0pt}psat}\ {\isacharparenleft}{\kern0pt}{\isasymlambda}{\isacharunderscore}{\kern0pt}{\isachardot}{\kern0pt}\ \isabound{u}{\isacharparenright}{\kern0pt}\ \isaconst{gml{\isacharunderscore}{\kern0pt}uZ}\ \isaconst{True}\ {\isasymand}\ \isaconst{gtg{\isacharunderscore}{\kern0pt}zv}\ {\isacharparenleft}{\kern0pt}{\isasymlambda}\isabound{z}{\isachardot}{\kern0pt}\ \isafree{mem}\ \isabound{z}\ \isabound{u}{\isacharparenright}{\kern0pt}\ \isafree{mem}\ \isavar{{\isasymeta}}\ {\isacharparenleft}{\kern0pt}\isaconst{gtg{\isacharunderscore}{\kern0pt}cT}\ \isavar{k}{\isacharparenright}{\kern0pt}}%
}%
\SNIP{Hybrids-Paper-Statements:thm:gtg-psat-rel-0}{%
\isakeywordONE{thm}\isamarkupfalse%
\ gtg{\isacharunderscore}{\kern0pt}psat{\isacharunderscore}{\kern0pt}rel%
\isanewline%
}%
\SNIP{Hybrids-Paper-Statements:thm:gtg-psat-rel-1}{%
\isa{\isaconst{zf{\isacharunderscore}{\kern0pt}syntax{\isachardot}{\kern0pt}zz{\isacharunderscore}{\kern0pt}zwf}\ {\isasymlbrace}\isaconst{roNot}{\isasymrbrace}\ {\isasymlbrace}\isaconst{roOr}{\isasymrbrace}\ {\isasymlbrace}\isaconst{roEq}{\isasymrbrace}\ {\isadigit{1}}{\isadigit{0}}\ {\isadigit{1}}{\isadigit{1}}\ \isavar{{\isasymphi}}\ {\isasymLongrightarrow}\ \isaconst{gml{\isacharunderscore}{\kern0pt}psat}\ \isavar{{\isasymeta}}\ {\isacharparenleft}{\kern0pt}\isaconst{gset{\isacharunderscore}{\kern0pt}ops{\isachardot}{\kern0pt}gz{\isacharunderscore}{\kern0pt}tr}\ \isaconst{gzEq}\ \isaconst{gzMem}\ \isaconst{gzAll}\ {\isacharparenleft}{\kern0pt}\isaconst{gtg{\isacharunderscore}{\kern0pt}rz}\ \isavar{k}\ \isavar{{\isasymphi}}{\isacharparenright}{\kern0pt}{\isacharparenright}{\kern0pt}\ \isavar{b}\ {\isacharequal}{\kern0pt}\ {\isacharparenleft}{\kern0pt}\isavar{b}\ {\isacharequal}{\kern0pt}\ \isaconst{gtg{\isacharunderscore}{\kern0pt}zv}\ {\isacharparenleft}{\kern0pt}{\isasymlambda}\isabound{z}{\isachardot}{\kern0pt}\ \isafree{mem}\ \isabound{z}\ {\isacharparenleft}{\kern0pt}\isavar{{\isasymeta}}\ \isavar{k}{\isacharparenright}{\kern0pt}{\isacharparenright}{\kern0pt}\ \isafree{mem}\ \isavar{{\isasymeta}}\ \isavar{{\isasymphi}}{\isacharparenright}{\kern0pt}}%
}%
\SNIP{Hybrids-Paper-Statements:thm:gtg-psat-zv-0}{%
\isakeywordONE{thm}\isamarkupfalse%
\ gtg{\isacharunderscore}{\kern0pt}psat{\isacharunderscore}{\kern0pt}zv%
\isanewline%
}%
\SNIP{Hybrids-Paper-Statements:thm:gtg-psat-zv-1}{%
\isa{\isaconst{zf{\isacharunderscore}{\kern0pt}syntax{\isachardot}{\kern0pt}zz{\isacharunderscore}{\kern0pt}zwf}\ {\isasymlbrace}\isaconst{roNot}{\isasymrbrace}\ {\isasymlbrace}\isaconst{roOr}{\isasymrbrace}\ {\isasymlbrace}\isaconst{roEq}{\isasymrbrace}\ {\isadigit{1}}{\isadigit{0}}\ {\isadigit{1}}{\isadigit{1}}\ \isavar{{\isasymphi}}\ {\isasymLongrightarrow}\ \isaconst{gml{\isacharunderscore}{\kern0pt}psat}\ \isavar{{\isasymeta}}\ {\isacharparenleft}{\kern0pt}\isaconst{gset{\isacharunderscore}{\kern0pt}ops{\isachardot}{\kern0pt}gz{\isacharunderscore}{\kern0pt}tr}\ \isaconst{gzEq}\ \isaconst{gzMem}\ \isaconst{gzAll}\ \isavar{{\isasymphi}}{\isacharparenright}{\kern0pt}\ \isavar{b}\ {\isacharequal}{\kern0pt}\ {\isacharparenleft}{\kern0pt}\isavar{b}\ {\isacharequal}{\kern0pt}\ \isaconst{gtg{\isacharunderscore}{\kern0pt}zv}\ {\isacharparenleft}{\kern0pt}{\isasymlambda}{\isacharunderscore}{\kern0pt}{\isachardot}{\kern0pt}\ \isaconst{True}{\isacharparenright}{\kern0pt}\ \isafree{mem}\ \isavar{{\isasymeta}}\ \isavar{{\isasymphi}}{\isacharparenright}{\kern0pt}}%
}%
\SNIP{Hybrids-Paper-Statements:context:gsig+1-0}{%
\isakeywordONE{context}\isamarkupfalse%
\ gsig%
}%
\SNIP{Hybrids-Paper-Statements:thm:gtg-cl-wfc-0}{%
\isakeywordONE{thm}\isamarkupfalse%
\ gtg{\isacharunderscore}{\kern0pt}cl{\isacharunderscore}{\kern0pt}wfc%
\isanewline%
}%
\SNIP{Hybrids-Paper-Statements:thm:gtg-cl-wfc-1}{%
\isa{{\isasymlbrakk}\isaconst{gtg{\isacharunderscore}{\kern0pt}cl}\ \isafree{W}\ \isavar{Ax}{\isacharsemicolon}{\kern0pt}\ \isaconst{wfcW}\ \isafree{W}\ \isavar{{\isasymGamma}}{\isasymrbrakk}\ {\isasymLongrightarrow}\ \isaconst{wfcW}\ \isafree{W}\ {\isacharparenleft}{\kern0pt}\isavar{Ax}\ {\isacharbar}{\kern0pt}{\isasymunion}{\isacharbar}{\kern0pt}\ \isavar{{\isasymGamma}}{\isacharparenright}{\kern0pt}}%
}%
\SNIP{Hybrids-Paper-Statements:thm:rim-per-W-0}{%
\isakeywordONE{thm}\isamarkupfalse%
\ rim{\isacharunderscore}{\kern0pt}per{\isacharunderscore}{\kern0pt}W%
\isanewline%
}%
\SNIP{Hybrids-Paper-Statements:thm:rim-per-W-1}{%
\isa{{\isasymlbrakk}{\isasymAnd}\isabound{D}\ \isabound{x}\ \isabound{x{\isacharprime}{\kern0pt}}\ \isabound{w}\ \isabound{es}\ \isabound{b}{\isachardot}{\kern0pt}\ {\isasymlbrakk}\isafree{W}\ \isabound{x}{\isacharsemicolon}{\kern0pt}\ \isafree{W}\ \isabound{x{\isacharprime}{\kern0pt}}{\isacharsemicolon}{\kern0pt}\ \isafree{W}\ \isabound{w}{\isacharsemicolon}{\kern0pt}\ {\isasymforall}\isabound{e}{\isasymin}\isaconst{set}\ \isabound{es}{\isachardot}{\kern0pt}\ \isafree{W}\ \isabound{e}{\isacharsemicolon}{\kern0pt}\ \isafree{W}\ \isabound{b}{\isasymrbrakk}\ {\isasymLongrightarrow}\ \isafree{W}\ {\isacharparenleft}{\kern0pt}\isavar{imp}\ \isabound{D}\ \isabound{x}\ \isabound{x{\isacharprime}{\kern0pt}}\ \isabound{w}\ \isabound{es}\ \isabound{b}{\isacharparenright}{\kern0pt}{\isacharsemicolon}{\kern0pt}\ {\isasymforall}\isabound{e}{\isasymin}\isaconst{set}\ \isavar{{\isasymrho}}{\isachardot}{\kern0pt}\ \isafree{W}\ \isabound{e}{\isacharsemicolon}{\kern0pt}\ \isafree{W}\ \isavar{z}{\isacharsemicolon}{\kern0pt}\ \isafree{W}\ \isavar{z{\isacharprime}{\kern0pt}}{\isasymrbrakk}\ {\isasymLongrightarrow}\ \isafree{W}\ {\isacharparenleft}{\kern0pt}\isaconst{rim{\isacharunderscore}{\kern0pt}per}\ \isavar{imp}\ \isavar{X}\ \isavar{{\isasymtau}}\ \isavar{{\isasymrho}}\ \isavar{z}\ \isavar{z{\isacharprime}{\kern0pt}}{\isacharparenright}{\kern0pt}}%
}%
\SNIP{Hybrids-Paper-Statements:context:gzw-found-decA-0}{%
\isakeywordONE{context}\isamarkupfalse%
\ gzw{\isacharunderscore}{\kern0pt}found{\isacharunderscore}{\kern0pt}decA%
}%
\SNIP{Hybrids-Paper-Statements:thm:gtg-dind-0}{%
\isakeywordONE{thm}\isamarkupfalse%
\ gtg{\isacharunderscore}{\kern0pt}dind%
\isanewline%
}%
\SNIP{Hybrids-Paper-Statements:thm:gtg-dind-1}{%
\isa{{\isasymlbrakk}\isaconst{gtg{\isacharunderscore}{\kern0pt}dfn}\ \isafree{mem}\ \isavar{Q}{\isacharsemicolon}{\kern0pt}\ {\isasymAnd}\isabound{x}{\isachardot}{\kern0pt}\ {\isacharparenleft}{\kern0pt}{\isasymAnd}\isabound{y}{\isachardot}{\kern0pt}\ \isafree{mem}\ \isabound{y}\ \isabound{x}\ {\isasymLongrightarrow}\ \isavar{Q}\ {\isacharparenleft}{\kern0pt}\isaconst{case{\isacharunderscore}{\kern0pt}nat}\ \isabound{y}\ \isavar{{\isasymeta}}{\isacharparenright}{\kern0pt}{\isacharparenright}{\kern0pt}\ {\isasymLongrightarrow}\ \isavar{Q}\ {\isacharparenleft}{\kern0pt}\isaconst{case{\isacharunderscore}{\kern0pt}nat}\ \isabound{x}\ \isavar{{\isasymeta}}{\isacharparenright}{\kern0pt}{\isasymrbrakk}\ {\isasymLongrightarrow}\ \isavar{Q}\ {\isacharparenleft}{\kern0pt}\isaconst{case{\isacharunderscore}{\kern0pt}nat}\ \isavar{x}\ \isavar{{\isasymeta}}{\isacharparenright}{\kern0pt}}%
}%
\SNIP{Hybrids-Paper-Statements:thm:gtg-found-hol-0}{%
\isakeywordONE{thm}\isamarkupfalse%
\ gtg{\isacharunderscore}{\kern0pt}found{\isacharunderscore}{\kern0pt}hol%
\isanewline%
}%
\SNIP{Hybrids-Paper-Statements:thm:gtg-found-hol-1}{%
\isa{\isafree{mem}\ \isavar{y{\isadigit{0}}{\isachardot}{\kern0pt}{\isadigit{0}}}\ \isavar{x}\ {\isasymLongrightarrow}\ {\isasymexists}\isabound{y}{\isachardot}{\kern0pt}\ \isafree{mem}\ \isabound{y}\ \isavar{x}\ {\isasymand}\ {\isacharparenleft}{\kern0pt}{\isasymforall}\isabound{z}{\isachardot}{\kern0pt}\ \isafree{mem}\ \isabound{z}\ \isabound{y}\ {\isasymlongrightarrow}\ {\isasymnot}\ \isafree{mem}\ \isabound{z}\ \isavar{x}{\isacharparenright}{\kern0pt}}%
}%
\SNIP{Hybrids-Paper-Statements:context:gzw-sepA-0}{%
\isakeywordONE{context}\isamarkupfalse%
\ gzw{\isacharunderscore}{\kern0pt}sepA%
}%
\SNIP{Hybrids-Paper-Statements:thm:gtg-dsep-0}{%
\isakeywordONE{thm}\isamarkupfalse%
\ gtg{\isacharunderscore}{\kern0pt}dsep%
\isanewline%
}%
\SNIP{Hybrids-Paper-Statements:thm:gtg-dsep-1}{%
\isa{\isaconst{gtg{\isacharunderscore}{\kern0pt}dfn}\ \isafree{mem}\ \isavar{Q}\ {\isasymLongrightarrow}\ {\isasymexists}\isabound{S}{\isachardot}{\kern0pt}\ {\isasymforall}\isabound{z}{\isachardot}{\kern0pt}\ \isafree{mem}\ \isabound{z}\ \isabound{S}\ {\isacharequal}{\kern0pt}\ {\isacharparenleft}{\kern0pt}\isafree{mem}\ \isabound{z}\ \isavar{A}\ {\isasymand}\ \isavar{Q}\ {\isacharparenleft}{\kern0pt}\isaconst{case{\isacharunderscore}{\kern0pt}nat}\ \isabound{z}\ \isavar{{\isasymrho}}{\isacharparenright}{\kern0pt}{\isacharparenright}{\kern0pt}}%
}%
\SNIP{Hybrids-Paper-Statements:thm:gtg-psep-0}{%
\isakeywordONE{thm}\isamarkupfalse%
\ gtg{\isacharunderscore}{\kern0pt}psep%
\isanewline%
}%
\SNIP{Hybrids-Paper-Statements:thm:gtg-psep-1}{%
\isa{{\isasymlbrakk}\isaconst{gset{\isacharunderscore}{\kern0pt}ops{\isachardot}{\kern0pt}pure{\isacharunderscore}{\kern0pt}fm}\ \isaconst{gzEq}\ \isaconst{gzMem}\ \isaconst{gzAll}\ {\isacharparenleft}{\kern0pt}\isaconst{Suc}\ \isavar{m}{\isacharparenright}{\kern0pt}\ \isavar{{\isasympsi}}{\isacharsemicolon}{\kern0pt}\ \isafree{gzv}\ {\isacharparenleft}{\kern0pt}{\isasymlambda}\isabound{i}{\isachardot}{\kern0pt}\ \isaconst{VS}\ {\isacharparenleft}{\kern0pt}\isavar{{\isasymeta}}\ \isabound{i}{\isacharparenright}{\kern0pt}{\isacharparenright}{\kern0pt}\ \isavar{a}\ {\isacharparenleft}{\kern0pt}\isaconst{VS}\ \isavar{A}{\isacharparenright}{\kern0pt}{\isasymrbrakk}\ {\isasymLongrightarrow}\ {\isasymexists}\isabound{S}{\isachardot}{\kern0pt}\ {\isasymforall}\isabound{z}{\isachardot}{\kern0pt}\ \isafree{mem}\ \isabound{z}\ \isabound{S}\ {\isacharequal}{\kern0pt}\ {\isacharparenleft}{\kern0pt}\isafree{mem}\ \isabound{z}\ \isavar{A}\ {\isasymand}\ \isaconst{gml{\isacharunderscore}{\kern0pt}psat}\ {\isacharparenleft}{\kern0pt}\isaconst{case{\isacharunderscore}{\kern0pt}nat}\ \isabound{z}\ \isavar{{\isasymeta}}{\isacharparenright}{\kern0pt}\ \isavar{{\isasympsi}}\ \isaconst{True}{\isacharparenright}{\kern0pt}}%
}%
\SNIP{Hybrids-Paper-Statements:context:gtg-pibF-0}{%
\isakeywordONE{context}\isamarkupfalse%
\ gtg{\isacharunderscore}{\kern0pt}pibF%
}%
\SNIP{Hybrids-Paper-Statements:thm:gtg-found-ind-0}{%
\isakeywordONE{thm}\isamarkupfalse%
\ gtg{\isacharunderscore}{\kern0pt}found{\isacharunderscore}{\kern0pt}ind%
\isanewline%
}%
\SNIP{Hybrids-Paper-Statements:thm:gtg-found-ind-1}{%
\isa{{\isasymlbrakk}\isaconst{wfcW}\ \isafree{W}\ \isavar{{\isasymGamma}}{\isacharsemicolon}{\kern0pt}\ \isafree{W}\ \isavar{p}{\isacharsemicolon}{\kern0pt}\ \isavar{{\isasymGamma}}\ {\isasymturnstile}\ \isafree{sS}\ \isavar{a}{\isacharsemicolon}{\kern0pt}\ {\isasymAnd}\isabound{{\isasymDelta}}\ \isabound{y}{\isachardot}{\kern0pt}\ {\isasymlbrakk}\isaconst{wfcW}\ \isafree{W}\ \isabound{{\isasymDelta}}{\isacharsemicolon}{\kern0pt}\ {\isasymAnd}\isabound{{\isasymphi}}{\isachardot}{\kern0pt}\ \isavar{{\isasymGamma}}\ {\isasymturnstile}\ \isabound{{\isasymphi}}\ {\isasymLongrightarrow}\ \isabound{{\isasymDelta}}\ {\isasymturnstile}\ \isabound{{\isasymphi}}{\isacharsemicolon}{\kern0pt}\ \isabound{{\isasymDelta}}\ {\isasymturnstile}\ \isafree{sS}\ \isabound{y}{\isasymrbrakk}\ {\isasymLongrightarrow}\ \isabound{{\isasymDelta}}\ {\isasymturnstile}\ \isaconst{bsub}\ \isabound{y}\ \isavar{p}\ \isactrlbold B{\isacharsemicolon}{\kern0pt}\ {\isasymAnd}\isabound{{\isasymDelta}}\ \isabound{x}{\isachardot}{\kern0pt}\ {\isasymlbrakk}\isaconst{wfcW}\ \isafree{W}\ \isabound{{\isasymDelta}}{\isacharsemicolon}{\kern0pt}\ {\isasymAnd}\isabound{{\isasymphi}}{\isachardot}{\kern0pt}\ \isavar{{\isasymGamma}}\ {\isasymturnstile}\ \isabound{{\isasymphi}}\ {\isasymLongrightarrow}\ \isabound{{\isasymDelta}}\ {\isasymturnstile}\ \isabound{{\isasymphi}}{\isacharsemicolon}{\kern0pt}\ \isabound{{\isasymDelta}}\ {\isasymturnstile}\ \isafree{sS}\ \isabound{x}{\isacharsemicolon}{\kern0pt}\ {\isasymAnd}\isabound{{\isasymDelta}{\isacharprime}{\kern0pt}}\ \isabound{y}{\isachardot}{\kern0pt}\ {\isasymlbrakk}\isaconst{wfcW}\ \isafree{W}\ \isabound{{\isasymDelta}{\isacharprime}{\kern0pt}}{\isacharsemicolon}{\kern0pt}\ {\isasymAnd}\isabound{{\isasymphi}}{\isachardot}{\kern0pt}\ \isabound{{\isasymDelta}}\ {\isasymturnstile}\ \isabound{{\isasymphi}}\ {\isasymLongrightarrow}\ \isabound{{\isasymDelta}{\isacharprime}{\kern0pt}}\ {\isasymturnstile}\ \isabound{{\isasymphi}}{\isacharsemicolon}{\kern0pt}\ \isabound{{\isasymDelta}{\isacharprime}{\kern0pt}}\ {\isasymturnstile}\ \isafree{sS}\ \isabound{y}{\isacharsemicolon}{\kern0pt}\ \isabound{{\isasymDelta}{\isacharprime}{\kern0pt}}\ {\isasymturnstile}\ \isafree{sMem}\ \isabound{y}\ \isabound{x}{\isasymrbrakk}\ {\isasymLongrightarrow}\ \isabound{{\isasymDelta}{\isacharprime}{\kern0pt}}\ {\isasymturnstile}\ \isaconst{bsub}\ \isabound{y}\ \isavar{p}{\isasymrbrakk}\ {\isasymLongrightarrow}\ \isabound{{\isasymDelta}}\ {\isasymturnstile}\ \isaconst{bsub}\ \isabound{x}\ \isavar{p}{\isasymrbrakk}\ {\isasymLongrightarrow}\ \isavar{{\isasymGamma}}\ {\isasymturnstile}\ \isaconst{bsub}\ \isavar{a}\ \isavar{p}}%
}%
\SNIP{Hybrids-Paper-Statements:thm:gtg-univ-zf-0}{%
\isakeywordONE{thm}\isamarkupfalse%
\ gtg{\isacharunderscore}{\kern0pt}univ{\isacharunderscore}{\kern0pt}zf%
\isanewline%
}%
\SNIP{Hybrids-Paper-Statements:thm:gtg-univ-zf-1}{%
\isa{{\isasymlbrakk}\isaconst{wfcW}\ \isafree{W}\ \isavar{{\isasymDelta}}{\isacharsemicolon}{\kern0pt}\ \isavar{{\isasymDelta}}\ {\isasymturnstile}\ \isafree{sS}\ \isavar{U}{\isacharsemicolon}{\kern0pt}\ \isavar{{\isasymDelta}}\ {\isasymturnstile}\ \isaconst{gml{\isacharunderscore}{\kern0pt}Univ{\isadigit{0}}}\ \isavar{U}{\isacharsemicolon}{\kern0pt}\ \isaconst{gtg{\isacharunderscore}{\kern0pt}zfax}\ \isavar{ax}{\isasymrbrakk}\ {\isasymLongrightarrow}\ \isavar{{\isasymDelta}}\ {\isasymturnstile}\ \isaconst{gzms}\ {\isacharbrackleft}{\kern0pt}\isavar{U}{\isacharbrackright}{\kern0pt}\ {\isasymdownharpoonleft}\ \isaconst{gz{\isacharunderscore}{\kern0pt}tr}\ {\isacharparenleft}{\kern0pt}\isaconst{gtg{\isacharunderscore}{\kern0pt}rz}\ {\isadigit{0}}\ \isavar{ax}{\isacharparenright}{\kern0pt}}%
}%
\SNIP{Hybrids-Paper-Statements:thm:gtg-rel-found-0}{%
\isakeywordONE{thm}\isamarkupfalse%
\ gtg{\isacharunderscore}{\kern0pt}rel{\isacharunderscore}{\kern0pt}found%
\isanewline%
}%
\SNIP{Hybrids-Paper-Statements:thm:gtg-rel-found-1}{%
\isa{{\isasymlbrakk}\isaconst{wfcW}\ \isafree{W}\ \isavar{{\isasymDelta}}{\isacharsemicolon}{\kern0pt}\ {\isasymAnd}\isabound{i}{\isachardot}{\kern0pt}\ \isavar{{\isasymDelta}}\ {\isasymturnstile}\ \isafree{sS}\ {\isacharparenleft}{\kern0pt}\isavar{{\isasymsigma}}\ \isabound{i}{\isacharparenright}{\kern0pt}{\isacharsemicolon}{\kern0pt}\ \isavar{{\isasymsigma}}\ \isavar{K}\ {\isacharequal}{\kern0pt}\ \isavar{U}{\isacharsemicolon}{\kern0pt}\ \isavar{{\isasymDelta}}\ {\isasymturnstile}\ \isaconst{gml{\isacharunderscore}{\kern0pt}Univ{\isadigit{0}}}\ \isavar{U}{\isasymrbrakk}\ {\isasymLongrightarrow}\ \isavar{{\isasymDelta}}\ {\isasymturnstile}\ \isaconst{gtg{\isacharunderscore}{\kern0pt}R}\ \isavar{K}\ \isavar{{\isasymsigma}}\ {\isacharparenleft}{\kern0pt}\isaconst{zf{\isacharunderscore}{\kern0pt}syntax{\isachardot}{\kern0pt}zf{\isacharunderscore}{\kern0pt}found}\ {\isasymlbrace}\isaconst{roNot}{\isasymrbrace}\ {\isasymlbrace}\isaconst{roOr}{\isasymrbrace}\ {\isadigit{1}}{\isadigit{0}}\ {\isadigit{1}}{\isadigit{1}}{\isacharparenright}{\kern0pt}}%
}%
\SNIP{Hybrids-Paper-Statements:thm:gtg-rel-zfax-0}{%
\isakeywordONE{thm}\isamarkupfalse%
\ gtg{\isacharunderscore}{\kern0pt}rel{\isacharunderscore}{\kern0pt}zfax%
\isanewline%
}%
\SNIP{Hybrids-Paper-Statements:thm:gtg-rel-zfax-1}{%
\isa{{\isasymlbrakk}\isaconst{gtg{\isacharunderscore}{\kern0pt}zfax}\ \isavar{ax}{\isacharsemicolon}{\kern0pt}\ \isaconst{wfcW}\ \isafree{W}\ \isavar{{\isasymDelta}}{\isacharsemicolon}{\kern0pt}\ {\isasymAnd}\isabound{i}{\isachardot}{\kern0pt}\ \isavar{{\isasymDelta}}\ {\isasymturnstile}\ \isafree{sS}\ {\isacharparenleft}{\kern0pt}\isavar{{\isasymsigma}}\ \isabound{i}{\isacharparenright}{\kern0pt}{\isacharsemicolon}{\kern0pt}\ \isavar{{\isasymsigma}}\ \isavar{K}\ {\isacharequal}{\kern0pt}\ \isavar{U}{\isacharsemicolon}{\kern0pt}\ \isavar{{\isasymDelta}}\ {\isasymturnstile}\ \isaconst{gml{\isacharunderscore}{\kern0pt}Univ{\isadigit{0}}}\ \isavar{U}{\isasymrbrakk}\ {\isasymLongrightarrow}\ \isavar{{\isasymDelta}}\ {\isasymturnstile}\ \isaconst{gtg{\isacharunderscore}{\kern0pt}R}\ \isavar{K}\ \isavar{{\isasymsigma}}\ \isavar{ax}}%
}%
\SNIP{Hybrids-Paper-Statements:context:gset-ops-0}{%
\isakeywordONE{context}\isamarkupfalse%
\ gset{\isacharunderscore}{\kern0pt}ops%
}%
\SNIP{Hybrids-Paper-Statements:thm:gtg-tr-ball-0}{%
\isakeywordONE{thm}\isamarkupfalse%
\ gtg{\isacharunderscore}{\kern0pt}tr{\isacharunderscore}{\kern0pt}ball%
\isanewline%
}%
\SNIP{Hybrids-Paper-Statements:thm:gtg-tr-ball-1}{%
\isa{\isaconst{gz{\isacharunderscore}{\kern0pt}tr}\ {\isacharparenleft}{\kern0pt}\isaconst{trm{\isacharunderscore}{\kern0pt}all{\isacharunderscore}{\kern0pt}prim{\isachardot}{\kern0pt}trmAll}\ {\isadigit{1}}{\isadigit{1}}\ {\isacharparenleft}{\kern0pt}\isactrlbold {\isasymnot}\isaconst{trm{\isacharunderscore}{\kern0pt}rel{\isadigit{2}}{\isacharunderscore}{\kern0pt}prim{\isachardot}{\kern0pt}trmRel}\ {\isadigit{1}}{\isadigit{0}}\ \isactrlbold v\isactrlsub {\isadigit{0}}\ {\isacharparenleft}{\kern0pt}\isaconst{trmVar}\ {\isacharparenleft}{\kern0pt}\isaconst{Suc}\ \isavar{j}{\isacharparenright}{\kern0pt}{\isacharparenright}{\kern0pt}\ \isactrlbold {\isasymor}\ \isavar{c}{\isacharparenright}{\kern0pt}{\isacharparenright}{\kern0pt}\ {\isacharequal}{\kern0pt}\ \isaconst{gml{\isacharunderscore}{\kern0pt}pB}\ {\isacharparenleft}{\kern0pt}\isaconst{trmVar}\ \isavar{j}{\isacharparenright}{\kern0pt}\ {\isacharparenleft}{\kern0pt}\isaconst{gz{\isacharunderscore}{\kern0pt}tr}\ \isavar{c}{\isacharparenright}{\kern0pt}}%
}%
\SNIP{Hybrids-Paper-Statements:thm:gx-tr-empty-0}{%
\isakeywordONE{thm}\isamarkupfalse%
\ gx{\isacharunderscore}{\kern0pt}tr{\isacharunderscore}{\kern0pt}empty%
\isanewline%
}%
\SNIP{Hybrids-Paper-Statements:thm:gx-tr-empty-1}{%
\isa{\isaconst{gx{\isacharunderscore}{\kern0pt}tr}\ {\isacharbraceleft}{\kern0pt}{\isacharbraceright}{\kern0pt}\ \isavar{ar}\ \isavar{A}\ \isavar{t}\ {\isacharequal}{\kern0pt}\ \isaconst{gz{\isacharunderscore}{\kern0pt}tr}\ \isavar{t}}%
}%
\SNIP{Hybrids-Paper-Statements:thm:gx-tr-pure-0}{%
\isakeywordONE{thm}\isamarkupfalse%
\ gx{\isacharunderscore}{\kern0pt}tr{\isacharunderscore}{\kern0pt}pure%
\isanewline%
}%
\SNIP{Hybrids-Paper-Statements:thm:gx-tr-pure-1}{%
\isa{{\isasymlbrakk}\isaconst{zf{\isacharunderscore}{\kern0pt}syntax{\isachardot}{\kern0pt}zz{\isacharunderscore}{\kern0pt}xwf}\ {\isasymlbrace}\isaconst{roNot}{\isasymrbrace}\ {\isasymlbrace}\isaconst{roOr}{\isasymrbrace}\ {\isasymlbrace}\isaconst{roEq}{\isasymrbrace}\ {\isadigit{1}}{\isadigit{0}}\ {\isadigit{1}}{\isadigit{1}}\ \isavar{X}\ \isavar{ar}\ \isavar{{\isasymphi}}{\isacharsemicolon}{\kern0pt}\ \isaconst{fresh}\ \isavar{k}\ \isavar{{\isasymphi}}{\isasymrbrakk}\ {\isasymLongrightarrow}\ \isaconst{pure{\isacharunderscore}{\kern0pt}fmX}\ \isavar{X}\ \isavar{ar}\ \isavar{A}\ \isavar{k}\ {\isacharparenleft}{\kern0pt}\isaconst{gx{\isacharunderscore}{\kern0pt}tr}\ \isavar{X}\ \isavar{ar}\ \isavar{A}\ \isavar{{\isasymphi}}{\isacharparenright}{\kern0pt}}%
}%
\SNIP{Hybrids-Paper-Statements:thm:gz-tr-pure-0}{%
\isakeywordONE{thm}\isamarkupfalse%
\ gz{\isacharunderscore}{\kern0pt}tr{\isacharunderscore}{\kern0pt}pure%
\isanewline%
}%
\SNIP{Hybrids-Paper-Statements:thm:gz-tr-pure-1}{%
\isa{{\isasymlbrakk}\isaconst{zf{\isacharunderscore}{\kern0pt}syntax{\isachardot}{\kern0pt}zz{\isacharunderscore}{\kern0pt}zwf}\ {\isasymlbrace}\isaconst{roNot}{\isasymrbrace}\ {\isasymlbrace}\isaconst{roOr}{\isasymrbrace}\ {\isasymlbrace}\isaconst{roEq}{\isasymrbrace}\ {\isadigit{1}}{\isadigit{0}}\ {\isadigit{1}}{\isadigit{1}}\ \isavar{{\isasymphi}}{\isacharsemicolon}{\kern0pt}\ \isaconst{fresh}\ \isavar{k}\ \isavar{{\isasymphi}}{\isasymrbrakk}\ {\isasymLongrightarrow}\ \isaconst{pure{\isacharunderscore}{\kern0pt}fm}\ \isavar{k}\ {\isacharparenleft}{\kern0pt}\isaconst{gz{\isacharunderscore}{\kern0pt}tr}\ \isavar{{\isasymphi}}{\isacharparenright}{\kern0pt}}%
}%
\SNIP{Hybrids-Paper-Statements:thm:pure-fmX-ex-0}{%
\isakeywordONE{thm}\isamarkupfalse%
\ pure{\isacharunderscore}{\kern0pt}fmX{\isacharunderscore}{\kern0pt}ex%
\isanewline%
}%
\SNIP{Hybrids-Paper-Statements:thm:pure-fmX-ex-1}{%
\isa{\isaconst{pure{\isacharunderscore}{\kern0pt}fmX}\ \isavar{X}\ \isavar{ar}\ \isavar{A}\ {\isacharparenleft}{\kern0pt}\isaconst{Suc}\ \isavar{k}{\isacharparenright}{\kern0pt}\ \isavar{p}\ {\isasymLongrightarrow}\ \isaconst{pure{\isacharunderscore}{\kern0pt}fmX}\ \isavar{X}\ \isavar{ar}\ \isavar{A}\ \isavar{k}\ {\isacharparenleft}{\kern0pt}\isactrlbold {\isasymnot}\isafree{sAll}\ {\isacharparenleft}{\kern0pt}\isactrlbold {\isasymlambda}{\isacharparenleft}{\kern0pt}\isactrlbold {\isasymnot}\isavar{p}{\isacharparenright}{\kern0pt}{\isacharparenright}{\kern0pt}{\isacharparenright}{\kern0pt}}%
}%
\SNIP{Hybrids-Paper-Statements:thm:pure-fmX-0}{%
\isakeywordONE{thm}\isamarkupfalse%
\ pure{\isacharunderscore}{\kern0pt}fmX{\isachardot}{\kern0pt}induct%
\isanewline%
}%
\SNIP{Hybrids-Paper-Statements:thm:pure-fmX-1}{%
\isa{{\isasymlbrakk}\isaconst{pure{\isacharunderscore}{\kern0pt}fmX}\ \isavar{X}\ \isavar{ar}\ \isavar{A}\ \isavar{x{\isadigit{1}}{\isachardot}{\kern0pt}{\isadigit{0}}}\ \isavar{x{\isadigit{2}}{\isachardot}{\kern0pt}{\isadigit{0}}}{\isacharsemicolon}{\kern0pt}\ {\isasymAnd}\isabound{i}\ \isabound{k}\ \isabound{j}{\isachardot}{\kern0pt}\ {\isasymlbrakk}\isabound{i}\ {\isacharless}{\kern0pt}\ \isabound{k}{\isacharsemicolon}{\kern0pt}\ \isabound{j}\ {\isacharless}{\kern0pt}\ \isabound{k}{\isasymrbrakk}\ {\isasymLongrightarrow}\ \isavar{P}\ \isabound{k}\ {\isacharparenleft}{\kern0pt}\isafree{sMem}\ {\isacharparenleft}{\kern0pt}\isaconst{trmVar}\ \isabound{i}{\isacharparenright}{\kern0pt}\ {\isacharparenleft}{\kern0pt}\isaconst{trmVar}\ \isabound{j}{\isacharparenright}{\kern0pt}{\isacharparenright}{\kern0pt}{\isacharsemicolon}{\kern0pt}\ {\isasymAnd}\isabound{i}\ \isabound{k}\ \isabound{j}{\isachardot}{\kern0pt}\ {\isasymlbrakk}\isabound{i}\ {\isacharless}{\kern0pt}\ \isabound{k}{\isacharsemicolon}{\kern0pt}\ \isabound{j}\ {\isacharless}{\kern0pt}\ \isabound{k}{\isasymrbrakk}\ {\isasymLongrightarrow}\ \isavar{P}\ \isabound{k}\ {\isacharparenleft}{\kern0pt}\isafree{sEq}\ {\isacharparenleft}{\kern0pt}\isaconst{trmVar}\ \isabound{i}{\isacharparenright}{\kern0pt}\ {\isacharparenleft}{\kern0pt}\isaconst{trmVar}\ \isabound{j}{\isacharparenright}{\kern0pt}{\isacharparenright}{\kern0pt}{\isacharsemicolon}{\kern0pt}\ {\isasymAnd}\isabound{k}\ \isabound{p}{\isachardot}{\kern0pt}\ {\isasymlbrakk}\isaconst{pure{\isacharunderscore}{\kern0pt}fmX}\ \isavar{X}\ \isavar{ar}\ \isavar{A}\ \isabound{k}\ \isabound{p}{\isacharsemicolon}{\kern0pt}\ \isavar{P}\ \isabound{k}\ \isabound{p}{\isasymrbrakk}\ {\isasymLongrightarrow}\ \isavar{P}\ \isabound{k}\ {\isacharparenleft}{\kern0pt}\isactrlbold {\isasymnot}\isabound{p}{\isacharparenright}{\kern0pt}{\isacharsemicolon}{\kern0pt}\ {\isasymAnd}\isabound{k}\ \isabound{p}\ \isabound{q}{\isachardot}{\kern0pt}\ {\isasymlbrakk}\isaconst{pure{\isacharunderscore}{\kern0pt}fmX}\ \isavar{X}\ \isavar{ar}\ \isavar{A}\ \isabound{k}\ \isabound{p}{\isacharsemicolon}{\kern0pt}\ \isavar{P}\ \isabound{k}\ \isabound{p}{\isacharsemicolon}{\kern0pt}\ \isaconst{pure{\isacharunderscore}{\kern0pt}fmX}\ \isavar{X}\ \isavar{ar}\ \isavar{A}\ \isabound{k}\ \isabound{q}{\isacharsemicolon}{\kern0pt}\ \isavar{P}\ \isabound{k}\ \isabound{q}{\isasymrbrakk}\ {\isasymLongrightarrow}\ \isavar{P}\ \isabound{k}\ {\isacharparenleft}{\kern0pt}\isabound{p}\ \isactrlbold {\isasymor}\ \isabound{q}{\isacharparenright}{\kern0pt}{\isacharsemicolon}{\kern0pt}\ {\isasymAnd}\isabound{k}\ \isabound{p}{\isachardot}{\kern0pt}\ {\isasymlbrakk}\isaconst{pure{\isacharunderscore}{\kern0pt}fmX}\ \isavar{X}\ \isavar{ar}\ \isavar{A}\ {\isacharparenleft}{\kern0pt}\isaconst{Suc}\ \isabound{k}{\isacharparenright}{\kern0pt}\ \isabound{p}{\isacharsemicolon}{\kern0pt}\ \isavar{P}\ {\isacharparenleft}{\kern0pt}\isaconst{Suc}\ \isabound{k}{\isacharparenright}{\kern0pt}\ \isabound{p}{\isasymrbrakk}\ {\isasymLongrightarrow}\ \isavar{P}\ \isabound{k}\ {\isacharparenleft}{\kern0pt}\isafree{sAll}\ {\isacharparenleft}{\kern0pt}\isactrlbold {\isasymlambda}\isabound{p}{\isacharparenright}{\kern0pt}{\isacharparenright}{\kern0pt}{\isacharsemicolon}{\kern0pt}\ {\isasymAnd}\isabound{c}\ \isabound{ts}\ \isabound{k}{\isachardot}{\kern0pt}\ {\isasymlbrakk}\isabound{c}\ {\isasymin}\ \isavar{X}{\isacharsemicolon}{\kern0pt}\ \isaconst{length}\ \isabound{ts}\ {\isacharequal}{\kern0pt}\ \isavar{ar}\ \isabound{c}{\isacharsemicolon}{\kern0pt}\ {\isasymforall}\isabound{t}{\isasymin}\isaconst{set}\ \isabound{ts}{\isachardot}{\kern0pt}\ {\isasymexists}\isabound{i}{\isachardot}{\kern0pt}\ \isabound{t}\ {\isacharequal}{\kern0pt}\ \isaconst{trmVar}\ \isabound{i}\ {\isasymand}\ \isabound{i}\ {\isacharless}{\kern0pt}\ \isabound{k}{\isasymrbrakk}\ {\isasymLongrightarrow}\ \isavar{P}\ \isabound{k}\ {\isacharparenleft}{\kern0pt}\isavar{A}\ \isabound{c}\ \isabound{ts}{\isacharparenright}{\kern0pt}{\isasymrbrakk}\ {\isasymLongrightarrow}\ \isavar{P}\ \isavar{x{\isadigit{1}}{\isachardot}{\kern0pt}{\isadigit{0}}}\ \isavar{x{\isadigit{2}}{\isachardot}{\kern0pt}{\isadigit{0}}}}%
}%
\SNIP{Hybrids-Paper-Statements:context:gx-empty-0}{%
\isakeywordONE{context}\isamarkupfalse%
\ gx{\isacharunderscore}{\kern0pt}empty%
}%
\SNIP{Hybrids-Paper-Statements:thm:gx-J-ax-0}{%
\isakeywordONE{thm}\isamarkupfalse%
\ gx{\isacharunderscore}{\kern0pt}J{\isacharunderscore}{\kern0pt}ax%
\isanewline%
}%
\SNIP{Hybrids-Paper-Statements:thm:gx-J-ax-1}{%
\isa{{\isacharparenleft}{\kern0pt}{\isasymAnd}\isabound{{\isasymDelta}}{\isachardot}{\kern0pt}\ {\isasymlbrakk}\isaconst{wfcW}\ \isafree{W}\ \isabound{{\isasymDelta}}{\isacharsemicolon}{\kern0pt}\ {\isasymAnd}\isabound{i}{\isachardot}{\kern0pt}\ \isabound{i}\ {\isacharless}{\kern0pt}\ \isavar{K}\ {\isasymLongrightarrow}\ \isafree{sS}\ {\isacharparenleft}{\kern0pt}\isaconst{trmVar}\ \isabound{i}{\isacharparenright}{\kern0pt}\ {\isacharbar}{\kern0pt}{\isasymin}{\isacharbar}{\kern0pt}\ \isabound{{\isasymDelta}}{\isasymrbrakk}\ {\isasymLongrightarrow}\ \isabound{{\isasymDelta}}\ {\isasymturnstile}\ \isaconst{gxt}\ \isavar{c}{\isacharparenright}{\kern0pt}\ {\isasymLongrightarrow}\ \isaconst{gx{\isacharunderscore}{\kern0pt}J}\ \isavar{{\isasymGamma}}\ \isavar{c}}%
}%
\SNIP{Hybrids-Paper-Statements:thm:gx-case-allE-0}{%
\isakeywordONE{thm}\isamarkupfalse%
\ gx{\isacharunderscore}{\kern0pt}case{\isacharunderscore}{\kern0pt}allE%
\isanewline%
}%
\SNIP{Hybrids-Paper-Statements:thm:gx-case-allE-1}{%
\isa{{\isasymlbrakk}\isaconst{gxw}\ \isavar{b}{\isacharsemicolon}{\kern0pt}\ \isaconst{gxw}\ {\isacharparenleft}{\kern0pt}\isaconst{binst}\ \isavar{a}\ \isavar{b}{\isacharparenright}{\kern0pt}{\isacharsemicolon}{\kern0pt}\ \isaconst{gx{\isacharunderscore}{\kern0pt}J}\ \isavar{{\isasymGamma}}\ {\isacharparenleft}{\kern0pt}\isaconst{trm{\isacharunderscore}{\kern0pt}all{\isacharunderscore}{\kern0pt}prim{\isachardot}{\kern0pt}trmAll}\ {\isadigit{1}}{\isadigit{1}}\ \isavar{b}{\isacharparenright}{\kern0pt}{\isasymrbrakk}\ {\isasymLongrightarrow}\ \isaconst{gx{\isacharunderscore}{\kern0pt}J}\ \isavar{{\isasymGamma}}\ {\isacharparenleft}{\kern0pt}\isaconst{binst}\ \isavar{a}\ \isavar{b}{\isacharparenright}{\kern0pt}}%
}%
\SNIP{Hybrids-Paper-Statements:thm:gx-case-allI-0}{%
\isakeywordONE{thm}\isamarkupfalse%
\ gx{\isacharunderscore}{\kern0pt}case{\isacharunderscore}{\kern0pt}allI%
\isanewline%
}%
\SNIP{Hybrids-Paper-Statements:thm:gx-case-allI-1}{%
\isa{{\isasymlbrakk}{\isasymAnd}\isabound{{\isasympsi}}{\isachardot}{\kern0pt}\ \isabound{{\isasympsi}}\ {\isacharbar}{\kern0pt}{\isasymin}{\isacharbar}{\kern0pt}\ \isavar{{\isasymGamma}}\ {\isasymLongrightarrow}\ \isaconst{gxw}\ \isabound{{\isasympsi}}{\isacharsemicolon}{\kern0pt}\ \isaconst{gx{\isacharunderscore}{\kern0pt}J}\ {\isacharparenleft}{\kern0pt}{\isasymupharpoonleft}\isavar{{\isasymGamma}}{\isacharparenright}{\kern0pt}\ \isavar{b}{\isasymrbrakk}\ {\isasymLongrightarrow}\ \isaconst{gx{\isacharunderscore}{\kern0pt}J}\ \isavar{{\isasymGamma}}\ {\isacharparenleft}{\kern0pt}\isaconst{trm{\isacharunderscore}{\kern0pt}all{\isacharunderscore}{\kern0pt}prim{\isachardot}{\kern0pt}trmAll}\ {\isadigit{1}}{\isadigit{1}}\ \isavar{b}{\isacharparenright}{\kern0pt}}%
}%
\SNIP{Hybrids-Paper-Statements:thm:gx-case-disjE-0}{%
\isakeywordONE{thm}\isamarkupfalse%
\ gx{\isacharunderscore}{\kern0pt}case{\isacharunderscore}{\kern0pt}disjE%
\isanewline%
}%
\SNIP{Hybrids-Paper-Statements:thm:gx-case-disjE-1}{%
\isa{{\isasymlbrakk}\isaconst{gx{\isacharunderscore}{\kern0pt}J}\ \isavar{{\isasymGamma}}\ {\isacharparenleft}{\kern0pt}\isavar{a}\ \isactrlbold {\isasymor}\ \isavar{b}{\isacharparenright}{\kern0pt}{\isacharsemicolon}{\kern0pt}\ \isaconst{gx{\isacharunderscore}{\kern0pt}J}\ {\isacharparenleft}{\kern0pt}\isavar{a}\ {\isasymtriangleright}\ \isavar{{\isasymGamma}}{\isacharparenright}{\kern0pt}\ \isavar{c}{\isacharsemicolon}{\kern0pt}\ \isaconst{gx{\isacharunderscore}{\kern0pt}J}\ {\isacharparenleft}{\kern0pt}\isavar{b}\ {\isasymtriangleright}\ \isavar{{\isasymGamma}}{\isacharparenright}{\kern0pt}\ \isavar{c}{\isasymrbrakk}\ {\isasymLongrightarrow}\ \isaconst{gx{\isacharunderscore}{\kern0pt}J}\ \isavar{{\isasymGamma}}\ \isavar{c}}%
}%
\SNIP{Hybrids-Paper-Statements:thm:gx-case-disjI1-0}{%
\isakeywordONE{thm}\isamarkupfalse%
\ gx{\isacharunderscore}{\kern0pt}case{\isacharunderscore}{\kern0pt}disjI{\isadigit{1}}%
\isanewline%
}%
\SNIP{Hybrids-Paper-Statements:thm:gx-case-disjI1-1}{%
\isa{\isaconst{gx{\isacharunderscore}{\kern0pt}J}\ \isavar{{\isasymGamma}}\ \isavar{a}\ {\isasymLongrightarrow}\ \isaconst{gx{\isacharunderscore}{\kern0pt}J}\ \isavar{{\isasymGamma}}\ {\isacharparenleft}{\kern0pt}\isavar{a}\ \isactrlbold {\isasymor}\ \isavar{b}{\isacharparenright}{\kern0pt}}%
}%
\SNIP{Hybrids-Paper-Statements:thm:gx-case-disjI2-0}{%
\isakeywordONE{thm}\isamarkupfalse%
\ gx{\isacharunderscore}{\kern0pt}case{\isacharunderscore}{\kern0pt}disjI{\isadigit{2}}%
\isanewline%
}%
\SNIP{Hybrids-Paper-Statements:thm:gx-case-disjI2-1}{%
\isa{\isaconst{gx{\isacharunderscore}{\kern0pt}J}\ \isavar{{\isasymGamma}}\ \isavar{b}\ {\isasymLongrightarrow}\ \isaconst{gx{\isacharunderscore}{\kern0pt}J}\ \isavar{{\isasymGamma}}\ {\isacharparenleft}{\kern0pt}\isavar{a}\ \isactrlbold {\isasymor}\ \isavar{b}{\isacharparenright}{\kern0pt}}%
}%
\SNIP{Hybrids-Paper-Statements:thm:gx-case-dnegE-0}{%
\isakeywordONE{thm}\isamarkupfalse%
\ gx{\isacharunderscore}{\kern0pt}case{\isacharunderscore}{\kern0pt}dnegE%
\isanewline%
}%
\SNIP{Hybrids-Paper-Statements:thm:gx-case-dnegE-1}{%
\isa{\isaconst{gx{\isacharunderscore}{\kern0pt}J}\ \isavar{{\isasymGamma}}\ {\isacharparenleft}{\kern0pt}\isactrlbold {\isasymnot}\isactrlbold {\isasymnot}\isavar{a}{\isacharparenright}{\kern0pt}\ {\isasymLongrightarrow}\ \isaconst{gx{\isacharunderscore}{\kern0pt}J}\ \isavar{{\isasymGamma}}\ \isavar{a}}%
}%
\SNIP{Hybrids-Paper-Statements:thm:gx-case-eq-refl-0}{%
\isakeywordONE{thm}\isamarkupfalse%
\ gx{\isacharunderscore}{\kern0pt}case{\isacharunderscore}{\kern0pt}eq{\isacharunderscore}{\kern0pt}refl%
\isanewline%
}%
\SNIP{Hybrids-Paper-Statements:thm:gx-case-eq-refl-1}{%
\isa{\isaconst{gxw}\ {\isacharparenleft}{\kern0pt}\isavar{a}\ \isactrlbold {\isacharequal}{\kern0pt}\ \isavar{a}{\isacharparenright}{\kern0pt}\ {\isasymLongrightarrow}\ \isaconst{gx{\isacharunderscore}{\kern0pt}J}\ \isavar{{\isasymGamma}}\ {\isacharparenleft}{\kern0pt}\isavar{a}\ \isactrlbold {\isacharequal}{\kern0pt}\ \isavar{a}{\isacharparenright}{\kern0pt}}%
}%
\SNIP{Hybrids-Paper-Statements:thm:gx-case-eq-subs-0}{%
\isakeywordONE{thm}\isamarkupfalse%
\ gx{\isacharunderscore}{\kern0pt}case{\isacharunderscore}{\kern0pt}eq{\isacharunderscore}{\kern0pt}subs%
\isanewline%
}%
\SNIP{Hybrids-Paper-Statements:thm:gx-case-eq-subs-1}{%
\isa{{\isasymlbrakk}\isaconst{gxw}\ {\isacharparenleft}{\kern0pt}\isavar{a}\ \isactrlbold {\isacharequal}{\kern0pt}\ \isavar{b}{\isacharparenright}{\kern0pt}{\isacharsemicolon}{\kern0pt}\ \isaconst{gxw}\ {\isacharparenleft}{\kern0pt}{\isacharbrackleft}{\kern0pt}\isavar{i}{\isasymZpinj}\isavar{a}{\isacharbrackright}{\kern0pt}\isavar{c}{\isacharparenright}{\kern0pt}{\isacharsemicolon}{\kern0pt}\ \isaconst{gx{\isacharunderscore}{\kern0pt}J}\ \isavar{{\isasymGamma}}\ {\isacharparenleft}{\kern0pt}\isavar{a}\ \isactrlbold {\isacharequal}{\kern0pt}\ \isavar{b}{\isacharparenright}{\kern0pt}{\isacharsemicolon}{\kern0pt}\ \isaconst{gx{\isacharunderscore}{\kern0pt}J}\ \isavar{{\isasymGamma}}\ {\isacharparenleft}{\kern0pt}{\isacharbrackleft}{\kern0pt}\isavar{i}{\isasymZpinj}\isavar{a}{\isacharbrackright}{\kern0pt}\isavar{c}{\isacharparenright}{\kern0pt}{\isasymrbrakk}\ {\isasymLongrightarrow}\ \isaconst{gx{\isacharunderscore}{\kern0pt}J}\ \isavar{{\isasymGamma}}\ {\isacharparenleft}{\kern0pt}{\isacharbrackleft}{\kern0pt}\isavar{i}{\isasymZpinj}\isavar{b}{\isacharbrackright}{\kern0pt}\isavar{c}{\isacharparenright}{\kern0pt}}%
}%
\SNIP{Hybrids-Paper-Statements:thm:gx-case-eq-sym-0}{%
\isakeywordONE{thm}\isamarkupfalse%
\ gx{\isacharunderscore}{\kern0pt}case{\isacharunderscore}{\kern0pt}eq{\isacharunderscore}{\kern0pt}sym%
\isanewline%
}%
\SNIP{Hybrids-Paper-Statements:thm:gx-case-eq-sym-1}{%
\isa{\isaconst{gx{\isacharunderscore}{\kern0pt}J}\ \isavar{{\isasymGamma}}\ {\isacharparenleft}{\kern0pt}\isavar{a}\ \isactrlbold {\isacharequal}{\kern0pt}\ \isavar{b}{\isacharparenright}{\kern0pt}\ {\isasymLongrightarrow}\ \isaconst{gx{\isacharunderscore}{\kern0pt}J}\ \isavar{{\isasymGamma}}\ {\isacharparenleft}{\kern0pt}\isavar{b}\ \isactrlbold {\isacharequal}{\kern0pt}\ \isavar{a}{\isacharparenright}{\kern0pt}}%
}%
\SNIP{Hybrids-Paper-Statements:thm:gx-case-eq-trans-0}{%
\isakeywordONE{thm}\isamarkupfalse%
\ gx{\isacharunderscore}{\kern0pt}case{\isacharunderscore}{\kern0pt}eq{\isacharunderscore}{\kern0pt}trans%
\isanewline%
}%
\SNIP{Hybrids-Paper-Statements:thm:gx-case-eq-trans-1}{%
\isa{{\isasymlbrakk}\isaconst{gx{\isacharunderscore}{\kern0pt}J}\ \isavar{{\isasymGamma}}\ {\isacharparenleft}{\kern0pt}\isavar{a}\ \isactrlbold {\isacharequal}{\kern0pt}\ \isavar{b}{\isacharparenright}{\kern0pt}{\isacharsemicolon}{\kern0pt}\ \isaconst{gx{\isacharunderscore}{\kern0pt}J}\ \isavar{{\isasymGamma}}\ {\isacharparenleft}{\kern0pt}\isavar{b}\ \isactrlbold {\isacharequal}{\kern0pt}\ \isavar{c}{\isacharparenright}{\kern0pt}{\isasymrbrakk}\ {\isasymLongrightarrow}\ \isaconst{gx{\isacharunderscore}{\kern0pt}J}\ \isavar{{\isasymGamma}}\ {\isacharparenleft}{\kern0pt}\isavar{a}\ \isactrlbold {\isacharequal}{\kern0pt}\ \isavar{c}{\isacharparenright}{\kern0pt}}%
}%
\SNIP{Hybrids-Paper-Statements:thm:gx-case-exE-0}{%
\isakeywordONE{thm}\isamarkupfalse%
\ gx{\isacharunderscore}{\kern0pt}case{\isacharunderscore}{\kern0pt}exE%
\isanewline%
}%
\SNIP{Hybrids-Paper-Statements:thm:gx-case-exE-1}{%
\isa{{\isasymlbrakk}{\isasymAnd}\isabound{{\isasympsi}}{\isachardot}{\kern0pt}\ \isabound{{\isasympsi}}\ {\isacharbar}{\kern0pt}{\isasymin}{\isacharbar}{\kern0pt}\ \isavar{{\isasymGamma}}\ {\isasymLongrightarrow}\ \isaconst{gxw}\ \isabound{{\isasympsi}}{\isacharsemicolon}{\kern0pt}\ \isaconst{gxw}\ \isavar{c}{\isacharsemicolon}{\kern0pt}\ \isaconst{gx{\isacharunderscore}{\kern0pt}J}\ \isavar{{\isasymGamma}}\ {\isacharparenleft}{\kern0pt}\isactrlbold {\isasymnot}\isaconst{trm{\isacharunderscore}{\kern0pt}all{\isacharunderscore}{\kern0pt}prim{\isachardot}{\kern0pt}trmAll}\ {\isadigit{1}}{\isadigit{1}}\ {\isacharparenleft}{\kern0pt}\isactrlbold {\isasymnot}\isavar{b}{\isacharparenright}{\kern0pt}{\isacharparenright}{\kern0pt}{\isacharsemicolon}{\kern0pt}\ \isaconst{gx{\isacharunderscore}{\kern0pt}J}\ {\isacharparenleft}{\kern0pt}\isavar{b}\ {\isasymtriangleright}\ {\isasymupharpoonleft}\isavar{{\isasymGamma}}{\isacharparenright}{\kern0pt}\ {\isacharparenleft}{\kern0pt}{\isasymupharpoonleft}\isavar{c}{\isacharparenright}{\kern0pt}{\isasymrbrakk}\ {\isasymLongrightarrow}\ \isaconst{gx{\isacharunderscore}{\kern0pt}J}\ \isavar{{\isasymGamma}}\ \isavar{c}}%
}%
\SNIP{Hybrids-Paper-Statements:thm:gx-case-exI-0}{%
\isakeywordONE{thm}\isamarkupfalse%
\ gx{\isacharunderscore}{\kern0pt}case{\isacharunderscore}{\kern0pt}exI%
\isanewline%
}%
\SNIP{Hybrids-Paper-Statements:thm:gx-case-exI-1}{%
\isa{{\isasymlbrakk}\isaconst{gxw}\ \isavar{b}{\isacharsemicolon}{\kern0pt}\ \isaconst{gxw}\ {\isacharparenleft}{\kern0pt}\isaconst{binst}\ \isavar{a}\ \isavar{b}{\isacharparenright}{\kern0pt}{\isacharsemicolon}{\kern0pt}\ \isaconst{gx{\isacharunderscore}{\kern0pt}J}\ \isavar{{\isasymGamma}}\ {\isacharparenleft}{\kern0pt}\isaconst{binst}\ \isavar{a}\ \isavar{b}{\isacharparenright}{\kern0pt}{\isasymrbrakk}\ {\isasymLongrightarrow}\ \isaconst{gx{\isacharunderscore}{\kern0pt}J}\ \isavar{{\isasymGamma}}\ {\isacharparenleft}{\kern0pt}\isactrlbold {\isasymnot}\isaconst{trm{\isacharunderscore}{\kern0pt}all{\isacharunderscore}{\kern0pt}prim{\isachardot}{\kern0pt}trmAll}\ {\isadigit{1}}{\isadigit{1}}\ {\isacharparenleft}{\kern0pt}\isactrlbold {\isasymnot}\isavar{b}{\isacharparenright}{\kern0pt}{\isacharparenright}{\kern0pt}}%
}%
\SNIP{Hybrids-Paper-Statements:thm:gx-case-hyp-0}{%
\isakeywordONE{thm}\isamarkupfalse%
\ gx{\isacharunderscore}{\kern0pt}case{\isacharunderscore}{\kern0pt}hyp%
\isanewline%
}%
\SNIP{Hybrids-Paper-Statements:thm:gx-case-hyp-1}{%
\isa{\isaconst{gx{\isacharunderscore}{\kern0pt}J}\ {\isacharparenleft}{\kern0pt}\isavar{a}\ {\isasymtriangleright}\ \isavar{{\isasymGamma}}{\isacharparenright}{\kern0pt}\ \isavar{a}}%
}%
\SNIP{Hybrids-Paper-Statements:thm:gx-case-negI-0}{%
\isakeywordONE{thm}\isamarkupfalse%
\ gx{\isacharunderscore}{\kern0pt}case{\isacharunderscore}{\kern0pt}negI%
\isanewline%
}%
\SNIP{Hybrids-Paper-Statements:thm:gx-case-negI-1}{%
\isa{{\isasymlbrakk}{\isasymAnd}\isabound{{\isasymDelta}}\ \isabound{X}{\isachardot}{\kern0pt}\ {\isasymlbrakk}\isaconst{wfcW}\ \isafree{W}\ \isabound{{\isasymDelta}}{\isacharsemicolon}{\kern0pt}\ \isaconst{gzTh}\ \isabound{X}\ {\isacharbar}{\kern0pt}{\isasymsubseteq}{\isacharbar}{\kern0pt}\ \isabound{{\isasymDelta}}{\isacharsemicolon}{\kern0pt}\ {\isasymAnd}\isabound{i}{\isachardot}{\kern0pt}\ \isaconst{free}\ \isabound{i}\ \isavar{a}\ {\isasymLongrightarrow}\ \isabound{i}\ {\isacharbar}{\kern0pt}{\isasymin}{\isacharbar}{\kern0pt}\ \isabound{X}{\isasymrbrakk}\ {\isasymLongrightarrow}\ \isabound{{\isasymDelta}}\ {\isasymturnstile}\ \isaconst{gxt}\ \isavar{a}\ \isactrlbold B{\isacharsemicolon}{\kern0pt}\ \isaconst{gx{\isacharunderscore}{\kern0pt}J}\ {\isacharparenleft}{\kern0pt}\isavar{a}\ {\isasymtriangleright}\ \isavar{{\isasymGamma}}{\isacharparenright}{\kern0pt}\ \isavar{b}{\isacharsemicolon}{\kern0pt}\ \isaconst{gx{\isacharunderscore}{\kern0pt}J}\ {\isacharparenleft}{\kern0pt}\isavar{a}\ {\isasymtriangleright}\ \isavar{{\isasymGamma}}{\isacharparenright}{\kern0pt}\ {\isacharparenleft}{\kern0pt}\isactrlbold {\isasymnot}\isavar{b}{\isacharparenright}{\kern0pt}{\isasymrbrakk}\ {\isasymLongrightarrow}\ \isaconst{gx{\isacharunderscore}{\kern0pt}J}\ \isavar{{\isasymGamma}}\ {\isacharparenleft}{\kern0pt}\isactrlbold {\isasymnot}\isavar{a}{\isacharparenright}{\kern0pt}}%
}%
\SNIP{Hybrids-Paper-Statements:thm:gx-case-subs-0}{%
\isakeywordONE{thm}\isamarkupfalse%
\ gx{\isacharunderscore}{\kern0pt}case{\isacharunderscore}{\kern0pt}subs%
\isanewline%
}%
\SNIP{Hybrids-Paper-Statements:thm:gx-case-subs-1}{%
\isa{{\isasymlbrakk}\isaconst{gxw}\ \isavar{c}{\isacharsemicolon}{\kern0pt}\ {\isasymAnd}\isabound{{\isasympsi}}{\isachardot}{\kern0pt}\ \isabound{{\isasympsi}}\ {\isacharbar}{\kern0pt}{\isasymin}{\isacharbar}{\kern0pt}\ \isavar{{\isasymGamma}}\ {\isasymLongrightarrow}\ \isaconst{gxw}\ \isabound{{\isasympsi}}{\isacharsemicolon}{\kern0pt}\ \isaconst{gxw}\ {\isacharparenleft}{\kern0pt}\isavar{M}\ {\isasymdownharpoonright}\ \isavar{c}{\isacharparenright}{\kern0pt}{\isacharsemicolon}{\kern0pt}\ {\isasymAnd}\isabound{{\isasympsi}}{\isachardot}{\kern0pt}\ \isabound{{\isasympsi}}\ {\isacharbar}{\kern0pt}{\isasymin}{\isacharbar}{\kern0pt}\ \isavar{{\isasymGamma}}\ {\isasymLongrightarrow}\ \isaconst{gxw}\ {\isacharparenleft}{\kern0pt}\isavar{M}\ {\isasymdownharpoonright}\ \isabound{{\isasympsi}}{\isacharparenright}{\kern0pt}{\isacharsemicolon}{\kern0pt}\ \isaconst{gx{\isacharunderscore}{\kern0pt}J}\ \isavar{{\isasymGamma}}\ \isavar{c}{\isasymrbrakk}\ {\isasymLongrightarrow}\ \isaconst{gx{\isacharunderscore}{\kern0pt}J}\ {\isacharparenleft}{\kern0pt}\isavar{M}\ {\isasymdownharpoonright}\ \isavar{{\isasymGamma}}{\isacharparenright}{\kern0pt}\ {\isacharparenleft}{\kern0pt}\isavar{M}\ {\isasymdownharpoonright}\ \isavar{c}{\isacharparenright}{\kern0pt}}%
}%
\SNIP{Hybrids-Paper-Statements:thm:gx-case-wk1-0}{%
\isakeywordONE{thm}\isamarkupfalse%
\ gx{\isacharunderscore}{\kern0pt}case{\isacharunderscore}{\kern0pt}wk{\isadigit{1}}%
\isanewline%
}%
\SNIP{Hybrids-Paper-Statements:thm:gx-case-wk1-1}{%
\isa{\isaconst{gx{\isacharunderscore}{\kern0pt}J}\ \isavar{{\isasymGamma}}\ \isavar{c}\ {\isasymLongrightarrow}\ \isaconst{gx{\isacharunderscore}{\kern0pt}J}\ {\isacharparenleft}{\kern0pt}\isavar{a}\ {\isasymtriangleright}\ \isavar{{\isasymGamma}}{\isacharparenright}{\kern0pt}\ \isavar{c}}%
}%
\SNIP{Hybrids-Paper-Statements:thm:gx-zder-embed-0}{%
\isakeywordONE{thm}\isamarkupfalse%
\ gx{\isacharunderscore}{\kern0pt}zder{\isacharunderscore}{\kern0pt}embed%
\isanewline%
}%
\SNIP{Hybrids-Paper-Statements:thm:gx-zder-embed-1}{%
\isa{{\isasymlbrakk}{\isasymAnd}\isabound{a}\ \isabound{{\isasymDelta}}\ \isabound{X}{\isachardot}{\kern0pt}\ {\isasymlbrakk}\isavar{Dn}\ \isabound{a}{\isacharsemicolon}{\kern0pt}\ \isaconst{gxw}\ \isabound{a}{\isacharsemicolon}{\kern0pt}\ \isaconst{wfcW}\ \isafree{W}\ \isabound{{\isasymDelta}}{\isacharsemicolon}{\kern0pt}\ \isaconst{gzTh}\ \isabound{X}\ {\isacharbar}{\kern0pt}{\isasymsubseteq}{\isacharbar}{\kern0pt}\ \isabound{{\isasymDelta}}{\isacharsemicolon}{\kern0pt}\ {\isasymAnd}\isabound{i}{\isachardot}{\kern0pt}\ \isaconst{free}\ \isabound{i}\ \isabound{a}\ {\isasymLongrightarrow}\ \isabound{i}\ {\isacharbar}{\kern0pt}{\isasymin}{\isacharbar}{\kern0pt}\ \isabound{X}{\isasymrbrakk}\ {\isasymLongrightarrow}\ \isabound{{\isasymDelta}}\ {\isasymturnstile}\ \isaconst{gxt}\ \isabound{a}\ \isactrlbold B{\isacharsemicolon}{\kern0pt}\ {\isasymAnd}\isabound{c{\isacharprime}{\kern0pt}}\ \isabound{{\isasymGamma}{\isacharprime}{\kern0pt}}{\isachardot}{\kern0pt}\ {\isasymlbrakk}\isavar{AxP}\ \isabound{c{\isacharprime}{\kern0pt}}{\isacharsemicolon}{\kern0pt}\ \isaconst{gxw}\ \isabound{c{\isacharprime}{\kern0pt}}{\isasymrbrakk}\ {\isasymLongrightarrow}\ \isaconst{gx{\isacharunderscore}{\kern0pt}J}\ \isabound{{\isasymGamma}{\isacharprime}{\kern0pt}}\ \isabound{c{\isacharprime}{\kern0pt}}{\isacharsemicolon}{\kern0pt}\ \isaconst{prf{\isacharunderscore}{\kern0pt}derives{\isachardot}{\kern0pt}valid}\ {\isacharparenleft}{\kern0pt}\isaconst{gx{\isacharunderscore}{\kern0pt}zder}\ \isavar{Dn}\ \isavar{AxP}{\isacharparenright}{\kern0pt}\ \isavar{P}{\isacharsemicolon}{\kern0pt}\ \isaconst{zf{\isacharunderscore}{\kern0pt}syntax{\isachardot}{\kern0pt}zz{\isacharunderscore}{\kern0pt}xwf{\isacharunderscore}{\kern0pt}prf}\ {\isasymlbrace}\isaconst{roNot}{\isasymrbrace}\ {\isasymlbrace}\isaconst{roOr}{\isasymrbrace}\ {\isasymlbrace}\isaconst{roEq}{\isasymrbrace}\ {\isadigit{1}}{\isadigit{0}}\ {\isadigit{1}}{\isadigit{1}}\ \isafree{xops}\ \isafree{xar}\ \isavar{P}{\isacharsemicolon}{\kern0pt}\ \isavar{P}\ {\isasymC}{\isasymlbrakk}\isavar{{\isasymGamma}}\ {\isasymturnstile}\ \isavar{c}{\isasymrbrakk}{\isasymrbrakk}\ {\isasymLongrightarrow}\ \isaconst{gx{\isacharunderscore}{\kern0pt}J}\ \isavar{{\isasymGamma}}\ \isavar{c}}%
}%
\SNIP{Hybrids-Paper-Statements:thm:gx-zder-step-0}{%
\isakeywordONE{thm}\isamarkupfalse%
\ gx{\isacharunderscore}{\kern0pt}zder{\isacharunderscore}{\kern0pt}step%
\isanewline%
}%
\SNIP{Hybrids-Paper-Statements:thm:gx-zder-step-1}{%
\isa{{\isasymlbrakk}{\isasymAnd}\isabound{a}\ \isabound{{\isasymDelta}}\ \isabound{X}{\isachardot}{\kern0pt}\ {\isasymlbrakk}\isavar{Dn}\ \isabound{a}{\isacharsemicolon}{\kern0pt}\ \isaconst{gxw}\ \isabound{a}{\isacharsemicolon}{\kern0pt}\ \isaconst{wfcW}\ \isafree{W}\ \isabound{{\isasymDelta}}{\isacharsemicolon}{\kern0pt}\ \isaconst{gzTh}\ \isabound{X}\ {\isacharbar}{\kern0pt}{\isasymsubseteq}{\isacharbar}{\kern0pt}\ \isabound{{\isasymDelta}}{\isacharsemicolon}{\kern0pt}\ {\isasymAnd}\isabound{i}{\isachardot}{\kern0pt}\ \isaconst{free}\ \isabound{i}\ \isabound{a}\ {\isasymLongrightarrow}\ \isabound{i}\ {\isacharbar}{\kern0pt}{\isasymin}{\isacharbar}{\kern0pt}\ \isabound{X}{\isasymrbrakk}\ {\isasymLongrightarrow}\ \isabound{{\isasymDelta}}\ {\isasymturnstile}\ \isaconst{gxt}\ \isabound{a}\ \isactrlbold B{\isacharsemicolon}{\kern0pt}\ {\isasymAnd}\isabound{c{\isacharprime}{\kern0pt}}\ \isabound{{\isasymGamma}{\isacharprime}{\kern0pt}}{\isachardot}{\kern0pt}\ {\isasymlbrakk}\isavar{AxP}\ \isabound{c{\isacharprime}{\kern0pt}}{\isacharsemicolon}{\kern0pt}\ \isaconst{gxw}\ \isabound{c{\isacharprime}{\kern0pt}}{\isasymrbrakk}\ {\isasymLongrightarrow}\ \isaconst{gx{\isacharunderscore}{\kern0pt}J}\ \isabound{{\isasymGamma}{\isacharprime}{\kern0pt}}\ \isabound{c{\isacharprime}{\kern0pt}}{\isacharsemicolon}{\kern0pt}\ \isaconst{gx{\isacharunderscore}{\kern0pt}zder}\ \isavar{Dn}\ \isavar{AxP}\ \isavar{P}\ \isavar{{\isasymGamma}}\ \isavar{c}{\isacharsemicolon}{\kern0pt}\ \isaconst{zf{\isacharunderscore}{\kern0pt}syntax{\isachardot}{\kern0pt}zz{\isacharunderscore}{\kern0pt}xwf{\isacharunderscore}{\kern0pt}prf}\ {\isasymlbrace}\isaconst{roNot}{\isasymrbrace}\ {\isasymlbrace}\isaconst{roOr}{\isasymrbrace}\ {\isasymlbrace}\isaconst{roEq}{\isasymrbrace}\ {\isadigit{1}}{\isadigit{0}}\ {\isadigit{1}}{\isadigit{1}}\ \isafree{xops}\ \isafree{xar}\ \isavar{P}{\isacharsemicolon}{\kern0pt}\ {\isasymAnd}\isabound{{\isasymGamma}{\isacharprime}{\kern0pt}}\ \isabound{c{\isacharprime}{\kern0pt}}{\isachardot}{\kern0pt}\ \isavar{P}\ {\isasymC}{\isasymlbrakk}\isabound{{\isasymGamma}{\isacharprime}{\kern0pt}}\ {\isasymturnstile}\ \isabound{c{\isacharprime}{\kern0pt}}{\isasymrbrakk}\ {\isasymLongrightarrow}\ \isaconst{gx{\isacharunderscore}{\kern0pt}J}\ \isabound{{\isasymGamma}{\isacharprime}{\kern0pt}}\ \isabound{c{\isacharprime}{\kern0pt}}{\isacharsemicolon}{\kern0pt}\ {\isasymAnd}\isabound{{\isasympsi}}{\isachardot}{\kern0pt}\ \isabound{{\isasympsi}}\ {\isacharbar}{\kern0pt}{\isasymin}{\isacharbar}{\kern0pt}\ \isavar{{\isasymGamma}}\ {\isasymLongrightarrow}\ \isaconst{gxw}\ \isabound{{\isasympsi}}{\isacharsemicolon}{\kern0pt}\ \isaconst{gxw}\ \isavar{c}{\isasymrbrakk}\ {\isasymLongrightarrow}\ \isaconst{gx{\isacharunderscore}{\kern0pt}J}\ \isavar{{\isasymGamma}}\ \isavar{c}}%
}%
\SNIP{Hybrids-Paper-Statements:context:gx-set-0}{%
\isakeywordONE{context}\isamarkupfalse%
\ gx{\isacharunderscore}{\kern0pt}set%
}%
\SNIP{Hybrids-Paper-Statements:thm:gx-XD-D-0}{%
\isakeywordONE{thm}\isamarkupfalse%
\ gx{\isacharunderscore}{\kern0pt}XD{\isacharunderscore}{\kern0pt}D%
\isanewline%
}%
\SNIP{Hybrids-Paper-Statements:thm:gx-XD-D-1}{%
\isa{{\isasymlbrakk}\isaconst{gx{\isacharunderscore}{\kern0pt}XD}\ \isavar{{\isasymGamma}\isactrlsub {\isadigit{0}}}{\isacharsemicolon}{\kern0pt}\ \isaconst{wfcW}\ \isafree{W}\ \isavar{{\isasymDelta}}{\isacharsemicolon}{\kern0pt}\ {\isasymAnd}\isabound{{\isasympsi}}{\isachardot}{\kern0pt}\ \isavar{{\isasymGamma}\isactrlsub {\isadigit{0}}}\ {\isasymturnstile}\ \isabound{{\isasympsi}}\ {\isasymLongrightarrow}\ \isavar{{\isasymDelta}}\ {\isasymturnstile}\ \isabound{{\isasympsi}}{\isacharsemicolon}{\kern0pt}\ \isavar{op}\ {\isasymin}\ \isafree{xops}{\isacharsemicolon}{\kern0pt}\ \isaconst{length}\ \isavar{ts}\ {\isacharequal}{\kern0pt}\ \isafree{xar}\ \isavar{op}{\isacharsemicolon}{\kern0pt}\ {\isasymAnd}\isabound{t}{\isachardot}{\kern0pt}\ \isabound{t}\ {\isasymin}\ \isaconst{set}\ \isavar{ts}\ {\isasymLongrightarrow}\ \isavar{{\isasymDelta}}\ {\isasymturnstile}\ \isafree{sS}\ \isabound{t}{\isasymrbrakk}\ {\isasymLongrightarrow}\ \isavar{{\isasymDelta}}\ {\isasymturnstile}\ \isafree{XA}\ \isavar{op}\ \isavar{ts}\ \isactrlbold B}%
}%
\SNIP{Hybrids-Paper-Statements:thm:gx-inst-subs-0}{%
\isakeywordONE{thm}\isamarkupfalse%
\ gx{\isacharunderscore}{\kern0pt}inst{\isacharunderscore}{\kern0pt}subs%
\isanewline%
}%
\SNIP{Hybrids-Paper-Statements:thm:gx-inst-subs-1}{%
\isa{{\isasymlbrakk}\isaconst{pure{\isacharunderscore}{\kern0pt}fmX}\ \isafree{xops}\ \isafree{xar}\ \isafree{XA}\ {\isacharparenleft}{\kern0pt}\isaconst{Suc}\ {\isacharparenleft}{\kern0pt}\isaconst{Suc}\ \isavar{k}{\isacharparenright}{\kern0pt}{\isacharparenright}{\kern0pt}\ \isavar{{\isasympsi}}{\isacharsemicolon}{\kern0pt}\ \isavar{{\isasymDelta}}\ {\isasymturnstile}\ \isafree{sEq}\ \isavar{a}\ \isavar{b}{\isacharsemicolon}{\kern0pt}\ \isavar{{\isasymDelta}}\ {\isasymturnstile}\ \isaconst{gzms}\ {\isacharbrackleft}{\kern0pt}\isavar{u}{\isacharcomma}{\kern0pt}\ \isavar{a}{\isacharbrackright}{\kern0pt}\ {\isasymdownharpoonleft}\ \isavar{{\isasympsi}}{\isacharsemicolon}{\kern0pt}\ \isafree{W}\ \isavar{u}{\isasymrbrakk}\ {\isasymLongrightarrow}\ \isavar{{\isasymDelta}}\ {\isasymturnstile}\ \isaconst{gzms}\ {\isacharbrackleft}{\kern0pt}\isavar{u}{\isacharcomma}{\kern0pt}\ \isavar{b}{\isacharbrackright}{\kern0pt}\ {\isasymdownharpoonleft}\ \isavar{{\isasympsi}}}%
}%
\SNIP{Hybrids-Paper-Statements:context:gx-core-0}{%
\isakeywordONE{context}\isamarkupfalse%
\ gx{\isacharunderscore}{\kern0pt}core%
}%
\SNIP{Hybrids-Paper-Statements:thm:gx-ax-rep-0}{%
\isakeywordONE{thm}\isamarkupfalse%
\ gx{\isacharunderscore}{\kern0pt}ax{\isacharunderscore}{\kern0pt}rep%
\isanewline%
}%
\SNIP{Hybrids-Paper-Statements:thm:gx-ax-rep-1}{%
\isa{{\isasymlbrakk}\isaconst{gxw}\ {\isacharparenleft}{\kern0pt}\isaconst{zf{\isacharunderscore}{\kern0pt}syntax{\isachardot}{\kern0pt}zf{\isacharunderscore}{\kern0pt}rep}\ {\isasymlbrace}\isaconst{roNot}{\isasymrbrace}\ {\isasymlbrace}\isaconst{roOr}{\isasymrbrace}\ {\isasymlbrace}\isaconst{roEq}{\isasymrbrace}\ {\isadigit{1}}{\isadigit{0}}\ {\isadigit{1}}{\isadigit{1}}\ \isavar{{\isasymphi}}{\isacharparenright}{\kern0pt}{\isacharsemicolon}{\kern0pt}\ \isaconst{gx{\isacharunderscore}{\kern0pt}XD}\ {\isacharbraceleft}{\kern0pt}{\isacharbar}{\kern0pt}{\isacharbar}{\kern0pt}{\isacharbraceright}{\kern0pt}{\isasymrbrakk}\ {\isasymLongrightarrow}\ \isaconst{gx{\isacharunderscore}{\kern0pt}J}\ \isavar{{\isasymGamma}}\ {\isacharparenleft}{\kern0pt}\isaconst{zf{\isacharunderscore}{\kern0pt}syntax{\isachardot}{\kern0pt}zf{\isacharunderscore}{\kern0pt}rep}\ {\isasymlbrace}\isaconst{roNot}{\isasymrbrace}\ {\isasymlbrace}\isaconst{roOr}{\isasymrbrace}\ {\isasymlbrace}\isaconst{roEq}{\isasymrbrace}\ {\isadigit{1}}{\isadigit{0}}\ {\isadigit{1}}{\isadigit{1}}\ \isavar{{\isasymphi}}{\isacharparenright}{\kern0pt}}%
}%
\SNIP{Hybrids-Paper-Statements:thm:gx-rep-inst-0}{%
\isakeywordONE{thm}\isamarkupfalse%
\ gx{\isacharunderscore}{\kern0pt}rep{\isacharunderscore}{\kern0pt}inst%
\isanewline%
}%
\SNIP{Hybrids-Paper-Statements:thm:gx-rep-inst-1}{%
\isa{{\isasymlbrakk}\isaconst{wfcW}\ \isafree{W}\ \isavar{{\isasymGamma}}{\isacharsemicolon}{\kern0pt}\ \isaconst{pure{\isacharunderscore}{\kern0pt}fmX}\ \isafree{xops}\ \isafree{xar}\ \isafree{XA}\ {\isacharparenleft}{\kern0pt}\isaconst{Suc}\ {\isacharparenleft}{\kern0pt}\isaconst{Suc}\ \isavar{k}{\isacharparenright}{\kern0pt}{\isacharparenright}{\kern0pt}\ \isavar{{\isasympsi}}{\isacharsemicolon}{\kern0pt}\ {\isasymAnd}\isabound{i}{\isachardot}{\kern0pt}\ \isabound{i}\ {\isacharless}{\kern0pt}\ \isavar{k}\ {\isasymLongrightarrow}\ \isafree{sS}\ {\isacharparenleft}{\kern0pt}\isaconst{trmVar}\ \isabound{i}{\isacharparenright}{\kern0pt}\ {\isacharbar}{\kern0pt}{\isasymin}{\isacharbar}{\kern0pt}\ \isavar{{\isasymGamma}}{\isacharsemicolon}{\kern0pt}\ \isaconst{gx{\isacharunderscore}{\kern0pt}XD}\ \isavar{{\isasymGamma}\isactrlsub {\isadigit{0}}}{\isacharsemicolon}{\kern0pt}\ {\isasymAnd}\isabound{{\isasymphi}}{\isachardot}{\kern0pt}\ \isavar{{\isasymGamma}\isactrlsub {\isadigit{0}}}\ {\isasymturnstile}\ \isabound{{\isasymphi}}\ {\isasymLongrightarrow}\ \isavar{{\isasymGamma}}\ {\isasymturnstile}\ \isabound{{\isasymphi}}{\isasymrbrakk}\ {\isasymLongrightarrow}\ \isavar{{\isasymGamma}}\ {\isasymturnstile}\ \isaconst{gz{\isacharunderscore}{\kern0pt}rep{\isacharunderscore}{\kern0pt}tau}\ \isavar{{\isasympsi}}}%
}%
\SNIP{Hybrids-Paper-Statements:context:gx-dec-0}{%
\isakeywordONE{context}\isamarkupfalse%
\ gx{\isacharunderscore}{\kern0pt}dec%
}%
\SNIP{Hybrids-Paper-Statements:thm:gx-dec-tr-0}{%
\isakeywordONE{thm}\isamarkupfalse%
\ gx{\isacharunderscore}{\kern0pt}dec{\isacharunderscore}{\kern0pt}tr%
\isanewline%
}%
\SNIP{Hybrids-Paper-Statements:thm:gx-dec-tr-1}{%
\isa{{\isasymlbrakk}\isaconst{gxw}\ \isavar{a}{\isacharsemicolon}{\kern0pt}\ \isaconst{wfcW}\ \isafree{W}\ \isavar{{\isasymDelta}}{\isacharsemicolon}{\kern0pt}\ \isaconst{gzTh}\ \isavar{X}\ {\isacharbar}{\kern0pt}{\isasymsubseteq}{\isacharbar}{\kern0pt}\ \isavar{{\isasymDelta}}{\isacharsemicolon}{\kern0pt}\ {\isasymAnd}\isabound{i}{\isachardot}{\kern0pt}\ \isaconst{free}\ \isabound{i}\ \isavar{a}\ {\isasymLongrightarrow}\ \isabound{i}\ {\isacharbar}{\kern0pt}{\isasymin}{\isacharbar}{\kern0pt}\ \isavar{X}{\isacharsemicolon}{\kern0pt}\ \isaconst{gx{\isacharunderscore}{\kern0pt}XD}\ \isavar{{\isasymGamma}\isactrlsub {\isadigit{0}}}{\isacharsemicolon}{\kern0pt}\ {\isasymAnd}\isabound{{\isasympsi}}{\isachardot}{\kern0pt}\ \isavar{{\isasymGamma}\isactrlsub {\isadigit{0}}}\ {\isasymturnstile}\ \isabound{{\isasympsi}}\ {\isasymLongrightarrow}\ \isavar{{\isasymDelta}}\ {\isasymturnstile}\ \isabound{{\isasympsi}}{\isasymrbrakk}\ {\isasymLongrightarrow}\ \isavar{{\isasymDelta}}\ {\isasymturnstile}\ \isaconst{gxt}\ \isavar{a}\ \isactrlbold B}%
}%
\SNIP{Hybrids-Paper-Statements:thm:gz-decX-0}{%
\isakeywordONE{thm}\isamarkupfalse%
\ gz{\isacharunderscore}{\kern0pt}decX%
\isanewline%
}%
\SNIP{Hybrids-Paper-Statements:thm:gz-decX-1}{%
\isa{{\isasymlbrakk}\isaconst{pure{\isacharunderscore}{\kern0pt}fmX}\ \isafree{xops}\ \isafree{xar}\ \isafree{XA}\ \isavar{n}\ \isavar{{\isasymphi}}{\isacharsemicolon}{\kern0pt}\ \isaconst{wfcW}\ \isafree{W}\ \isavar{{\isasymDelta}}{\isacharsemicolon}{\kern0pt}\ \isaconst{gx{\isacharunderscore}{\kern0pt}XD}\ \isavar{{\isasymGamma}\isactrlsub {\isadigit{0}}}{\isacharsemicolon}{\kern0pt}\ {\isasymAnd}\isabound{{\isasympsi}}{\isachardot}{\kern0pt}\ \isavar{{\isasymGamma}\isactrlsub {\isadigit{0}}}\ {\isasymturnstile}\ \isabound{{\isasympsi}}\ {\isasymLongrightarrow}\ \isavar{{\isasymDelta}}\ {\isasymturnstile}\ \isabound{{\isasympsi}}{\isacharsemicolon}{\kern0pt}\ {\isasymAnd}\isabound{i}{\isachardot}{\kern0pt}\ \isabound{i}\ {\isacharless}{\kern0pt}\ \isavar{n}\ {\isasymLongrightarrow}\ \isavar{{\isasymDelta}}\ {\isasymturnstile}\ \isafree{sS}\ {\isacharparenleft}{\kern0pt}\isavar{{\isasymsigma}}\ \isabound{i}{\isacharparenright}{\kern0pt}{\isasymrbrakk}\ {\isasymLongrightarrow}\ \isavar{{\isasymDelta}}\ {\isasymturnstile}\ \isavar{{\isasymsigma}}\ {\isasymdownharpoonleft}\ \isavar{{\isasymphi}}\ \isactrlbold B}%
}%
\SNIP{Hybrids-Paper-Statements:thm:gz-decX-ms-0}{%
\isakeywordONE{thm}\isamarkupfalse%
\ gz{\isacharunderscore}{\kern0pt}decX{\isacharunderscore}{\kern0pt}ms%
\isanewline%
}%
\SNIP{Hybrids-Paper-Statements:thm:gz-decX-ms-1}{%
\isa{{\isasymlbrakk}\isaconst{pure{\isacharunderscore}{\kern0pt}fmX}\ \isafree{xops}\ \isafree{xar}\ \isafree{XA}\ {\isacharparenleft}{\kern0pt}\isaconst{length}\ \isavar{ts}\ {\isacharplus}{\kern0pt}\ \isavar{k}{\isacharparenright}{\kern0pt}\ \isavar{{\isasymphi}}{\isacharsemicolon}{\kern0pt}\ \isaconst{wfcW}\ \isafree{W}\ \isavar{{\isasymDelta}}{\isacharsemicolon}{\kern0pt}\ \isaconst{gx{\isacharunderscore}{\kern0pt}XD}\ \isavar{{\isasymGamma}\isactrlsub {\isadigit{0}}}{\isacharsemicolon}{\kern0pt}\ {\isasymAnd}\isabound{{\isasympsi}}{\isachardot}{\kern0pt}\ \isavar{{\isasymGamma}\isactrlsub {\isadigit{0}}}\ {\isasymturnstile}\ \isabound{{\isasympsi}}\ {\isasymLongrightarrow}\ \isavar{{\isasymDelta}}\ {\isasymturnstile}\ \isabound{{\isasympsi}}{\isacharsemicolon}{\kern0pt}\ {\isasymAnd}\isabound{t}{\isachardot}{\kern0pt}\ \isabound{t}\ {\isasymin}\ \isaconst{set}\ \isavar{ts}\ {\isasymLongrightarrow}\ \isavar{{\isasymDelta}}\ {\isasymturnstile}\ \isafree{sS}\ \isabound{t}{\isacharsemicolon}{\kern0pt}\ {\isasymAnd}\isabound{i}{\isachardot}{\kern0pt}\ \isabound{i}\ {\isacharless}{\kern0pt}\ \isavar{k}\ {\isasymLongrightarrow}\ \isavar{{\isasymDelta}}\ {\isasymturnstile}\ \isafree{sS}\ {\isacharparenleft}{\kern0pt}\isaconst{trmVar}\ \isabound{i}{\isacharparenright}{\kern0pt}{\isasymrbrakk}\ {\isasymLongrightarrow}\ \isavar{{\isasymDelta}}\ {\isasymturnstile}\ \isaconst{gzms}\ \isavar{ts}\ {\isasymdownharpoonleft}\ \isavar{{\isasymphi}}\ \isactrlbold B}%
}%
\SNIP{Hybrids-Paper-Statements:context:gx-lang-0}{%
\isakeywordONE{context}\isamarkupfalse%
\ gx{\isacharunderscore}{\kern0pt}lang%
}%
\SNIP{Hybrids-Paper-Statements:thm:gx-tr-fset-subf-0}{%
\isakeywordONE{thm}\isamarkupfalse%
\ gx{\isacharunderscore}{\kern0pt}tr{\isacharunderscore}{\kern0pt}fset{\isacharunderscore}{\kern0pt}subf%
\isanewline%
}%
\SNIP{Hybrids-Paper-Statements:thm:gx-tr-fset-subf-1}{%
\isa{{\isasymlbrakk}{\isasymAnd}\isabound{{\isasympsi}}{\isachardot}{\kern0pt}\ \isabound{{\isasympsi}}\ {\isacharbar}{\kern0pt}{\isasymin}{\isacharbar}{\kern0pt}\ \isavar{{\isasymGamma}}\ {\isasymLongrightarrow}\ \isaconst{gxw}\ \isabound{{\isasympsi}}{\isacharsemicolon}{\kern0pt}\ {\isasymAnd}\isabound{i}{\isachardot}{\kern0pt}\ {\isasymexists}\isabound{q}{\isachardot}{\kern0pt}\ \isavar{{\isasymsigma}}\ \isabound{i}\ {\isacharequal}{\kern0pt}\ \isaconst{trmVar}\ \isabound{q}{\isasymrbrakk}\ {\isasymLongrightarrow}\ \isaconst{gxt}\ {\isacharbar}{\kern0pt}{\isacharbackquote}{\kern0pt}{\isacharbar}{\kern0pt}\ {\isacharparenleft}{\kern0pt}{\isasymdownharpoonleft}{\isacharparenright}{\kern0pt}\ \isavar{{\isasymsigma}}\ {\isacharbar}{\kern0pt}{\isacharbackquote}{\kern0pt}{\isacharbar}{\kern0pt}\ \isavar{{\isasymGamma}}\ {\isacharequal}{\kern0pt}\ {\isacharparenleft}{\kern0pt}{\isasymdownharpoonleft}{\isacharparenright}{\kern0pt}\ \isavar{{\isasymsigma}}\ {\isacharbar}{\kern0pt}{\isacharbackquote}{\kern0pt}{\isacharbar}{\kern0pt}\ \isaconst{gxt}\ {\isacharbar}{\kern0pt}{\isacharbackquote}{\kern0pt}{\isacharbar}{\kern0pt}\ \isavar{{\isasymGamma}}}%
}%
\SNIP{Hybrids-Paper-Statements:thm:pure-fmX-gzsw-0}{%
\isakeywordONE{thm}\isamarkupfalse%
\ pure{\isacharunderscore}{\kern0pt}fmX{\isacharunderscore}{\kern0pt}gzsw%
\isanewline%
}%
\SNIP{Hybrids-Paper-Statements:thm:pure-fmX-gzsw-1}{%
\isa{\isaconst{pure{\isacharunderscore}{\kern0pt}fmX}\ \isafree{xops}\ \isafree{xar}\ \isafree{XA}\ {\isacharparenleft}{\kern0pt}\isaconst{Suc}\ {\isacharparenleft}{\kern0pt}\isaconst{Suc}\ \isavar{k}{\isacharparenright}{\kern0pt}{\isacharparenright}{\kern0pt}\ \isavar{{\isasymphi}}\ {\isasymLongrightarrow}\ \isaconst{pure{\isacharunderscore}{\kern0pt}fmX}\ \isafree{xops}\ \isafree{xar}\ \isafree{XA}\ {\isacharparenleft}{\kern0pt}\isaconst{Suc}\ {\isacharparenleft}{\kern0pt}\isaconst{Suc}\ \isavar{k}{\isacharparenright}{\kern0pt}{\isacharparenright}{\kern0pt}\ {\isacharparenleft}{\kern0pt}\isaconst{gzsw}\ {\isasymdownharpoonleft}\ \isavar{{\isasymphi}}{\isacharparenright}{\kern0pt}}%
}%
\SNIP{Hybrids-Paper-Statements:thm:pure-fmX-gzth-0}{%
\isakeywordONE{thm}\isamarkupfalse%
\ pure{\isacharunderscore}{\kern0pt}fmX{\isacharunderscore}{\kern0pt}gzth%
\isanewline%
}%
\SNIP{Hybrids-Paper-Statements:thm:pure-fmX-gzth-1}{%
\isa{{\isasymlbrakk}\isaconst{pure{\isacharunderscore}{\kern0pt}fmX}\ \isafree{xops}\ \isafree{xar}\ \isafree{XA}\ {\isacharparenleft}{\kern0pt}\isaconst{Suc}\ {\isacharparenleft}{\kern0pt}\isaconst{Suc}\ \isavar{k}{\isacharparenright}{\kern0pt}{\isacharparenright}{\kern0pt}\ \isavar{{\isasymphi}}{\isacharsemicolon}{\kern0pt}\ \isavar{dx}\ {\isacharless}{\kern0pt}\ \isavar{k}\ {\isacharplus}{\kern0pt}\ {\isadigit{4}}{\isacharsemicolon}{\kern0pt}\ \isavar{dy}\ {\isacharless}{\kern0pt}\ \isavar{k}\ {\isacharplus}{\kern0pt}\ {\isadigit{4}}{\isasymrbrakk}\ {\isasymLongrightarrow}\ \isaconst{pure{\isacharunderscore}{\kern0pt}fmX}\ \isafree{xops}\ \isafree{xar}\ \isafree{XA}\ {\isacharparenleft}{\kern0pt}\isavar{k}\ {\isacharplus}{\kern0pt}\ {\isadigit{4}}{\isacharparenright}{\kern0pt}\ {\isacharparenleft}{\kern0pt}\isaconst{gzth}\ \isavar{dx}\ \isavar{dy}\ {\isasymdownharpoonleft}\ \isavar{{\isasymphi}}{\isacharparenright}{\kern0pt}}%
}%
\SNIP{Hybrids-Paper-Statements:context:gsetW-empty-0}{%
\isakeywordONE{context}\isamarkupfalse%
\ gsetW{\isacharunderscore}{\kern0pt}empty%
}%
\SNIP{Hybrids-Paper-Statements:thm:gz-J-ax-0}{%
\isakeywordONE{thm}\isamarkupfalse%
\ gz{\isacharunderscore}{\kern0pt}J{\isacharunderscore}{\kern0pt}ax%
\isanewline%
}%
\SNIP{Hybrids-Paper-Statements:thm:gz-J-ax-1}{%
\isa{{\isacharparenleft}{\kern0pt}{\isasymAnd}\isabound{{\isasymDelta}}{\isachardot}{\kern0pt}\ {\isasymlbrakk}\isaconst{wfcW}\ \isafree{W}\ \isabound{{\isasymDelta}}{\isacharsemicolon}{\kern0pt}\ {\isasymAnd}\isabound{i}{\isachardot}{\kern0pt}\ \isabound{i}\ {\isacharless}{\kern0pt}\ \isavar{K}\ {\isasymLongrightarrow}\ \isafree{sS}\ {\isacharparenleft}{\kern0pt}\isaconst{trmVar}\ \isabound{i}{\isacharparenright}{\kern0pt}\ {\isacharbar}{\kern0pt}{\isasymin}{\isacharbar}{\kern0pt}\ \isabound{{\isasymDelta}}{\isasymrbrakk}\ {\isasymLongrightarrow}\ \isabound{{\isasymDelta}}\ {\isasymturnstile}\ \isaconst{gz{\isacharunderscore}{\kern0pt}tr}\ \isavar{c}{\isacharparenright}{\kern0pt}\ {\isasymLongrightarrow}\ \isaconst{gz{\isacharunderscore}{\kern0pt}J}\ \isavar{{\isasymGamma}}\ \isavar{c}}%
}%
\SNIP{Hybrids-Paper-Statements:thm:gz-J-closed-0}{%
\isakeywordONE{thm}\isamarkupfalse%
\ gz{\isacharunderscore}{\kern0pt}J{\isacharunderscore}{\kern0pt}closed%
\isanewline%
}%
\SNIP{Hybrids-Paper-Statements:thm:gz-J-closed-1}{%
\isa{{\isasymlbrakk}\isaconst{gz{\isacharunderscore}{\kern0pt}J}\ {\isacharbraceleft}{\kern0pt}{\isacharbar}{\kern0pt}{\isacharbar}{\kern0pt}{\isacharbraceright}{\kern0pt}\ \isavar{c}{\isacharsemicolon}{\kern0pt}\ {\isasymAnd}\isabound{i}{\isachardot}{\kern0pt}\ {\isasymnot}\ \isaconst{free}\ \isabound{i}\ \isavar{c}{\isasymrbrakk}\ {\isasymLongrightarrow}\ {\isacharbraceleft}{\kern0pt}{\isacharbar}{\kern0pt}{\isacharbar}{\kern0pt}{\isacharbraceright}{\kern0pt}\ {\isasymturnstile}\ \isaconst{gz{\isacharunderscore}{\kern0pt}tr}\ \isavar{c}}%
}%
\SNIP{Hybrids-Paper-Statements:thm:gz-J-contra-0}{%
\isakeywordONE{thm}\isamarkupfalse%
\ gz{\isacharunderscore}{\kern0pt}J{\isacharunderscore}{\kern0pt}contra%
\isanewline%
}%
\SNIP{Hybrids-Paper-Statements:thm:gz-J-contra-1}{%
\isa{{\isasymlbrakk}\isaconst{gz{\isacharunderscore}{\kern0pt}J}\ {\isacharbraceleft}{\kern0pt}{\isacharbar}{\kern0pt}{\isacharbar}{\kern0pt}{\isacharbraceright}{\kern0pt}\ {\isacharparenleft}{\kern0pt}\isactrlbold {\isasymnot}\isactrlbold v\isactrlsub {\isadigit{0}}\ \isactrlbold {\isacharequal}{\kern0pt}\ \isactrlbold v\isactrlsub {\isadigit{0}}{\isacharparenright}{\kern0pt}{\isacharsemicolon}{\kern0pt}\ \isafree{W}\ \isavar{c}{\isacharsemicolon}{\kern0pt}\ {\isasymAnd}\isabound{i}{\isachardot}{\kern0pt}\ {\isasymnot}\ \isaconst{free}\ \isabound{i}\ \isavar{c}{\isasymrbrakk}\ {\isasymLongrightarrow}\ {\isacharbraceleft}{\kern0pt}{\isacharbar}{\kern0pt}{\isacharbar}{\kern0pt}{\isacharbraceright}{\kern0pt}\ {\isasymturnstile}\ \isavar{c}}%
}%
\SNIP{Hybrids-Paper-Statements:thm:gz-strengthen-to-0}{%
\isakeywordONE{thm}\isamarkupfalse%
\ gz{\isacharunderscore}{\kern0pt}strengthen{\isacharunderscore}{\kern0pt}to%
\isanewline%
}%
\SNIP{Hybrids-Paper-Statements:thm:gz-strengthen-to-1}{%
\isa{{\isasymlbrakk}\isaconst{gzTh}\ \isavar{X{\isacharprime}{\kern0pt}}\ {\isacharbar}{\kern0pt}{\isasymunion}{\isacharbar}{\kern0pt}\ \isavar{{\isasymDelta}}\ {\isasymturnstile}\ \isavar{c}{\isacharsemicolon}{\kern0pt}\ \isaconst{wfcW}\ \isafree{W}\ \isavar{{\isasymDelta}}{\isacharsemicolon}{\kern0pt}\ {\isasymAnd}\isabound{j}{\isachardot}{\kern0pt}\ {\isasymlbrakk}\isabound{j}\ {\isacharbar}{\kern0pt}{\isasymin}{\isacharbar}{\kern0pt}\ \isavar{X{\isacharprime}{\kern0pt}}{\isacharsemicolon}{\kern0pt}\ \isabound{j}\ {\isacharbar}{\kern0pt}{\isasymnotin}{\isacharbar}{\kern0pt}\ \isavar{X}{\isasymrbrakk}\ {\isasymLongrightarrow}\ {\isasymnot}\ \isaconst{free}\ \isabound{j}\ \isavar{{\isasymDelta}}\ {\isasymand}\ {\isasymnot}\ \isaconst{free}\ \isabound{j}\ \isavar{c}{\isasymrbrakk}\ {\isasymLongrightarrow}\ \isaconst{gzTh}\ \isavar{X}\ {\isacharbar}{\kern0pt}{\isasymunion}{\isacharbar}{\kern0pt}\ \isavar{{\isasymDelta}}\ {\isasymturnstile}\ \isavar{c}}%
}%
\SNIP{Hybrids-Paper-Statements:thm:gz-zder-embed-0}{%
\isakeywordONE{thm}\isamarkupfalse%
\ gz{\isacharunderscore}{\kern0pt}zder{\isacharunderscore}{\kern0pt}embed%
\isanewline%
}%
\SNIP{Hybrids-Paper-Statements:thm:gz-zder-embed-1}{%
\isa{{\isasymlbrakk}{\isasymAnd}\isabound{a}\ \isabound{{\isasymDelta}}\ \isabound{X}{\isachardot}{\kern0pt}\ {\isasymlbrakk}\isavar{Dn}\ \isabound{a}{\isacharsemicolon}{\kern0pt}\ \isaconst{zf{\isacharunderscore}{\kern0pt}syntax{\isachardot}{\kern0pt}zz{\isacharunderscore}{\kern0pt}zwf}\ {\isasymlbrace}\isaconst{roNot}{\isasymrbrace}\ {\isasymlbrace}\isaconst{roOr}{\isasymrbrace}\ {\isasymlbrace}\isaconst{roEq}{\isasymrbrace}\ {\isadigit{1}}{\isadigit{0}}\ {\isadigit{1}}{\isadigit{1}}\ \isabound{a}{\isacharsemicolon}{\kern0pt}\ \isaconst{wfcW}\ \isafree{W}\ \isabound{{\isasymDelta}}{\isacharsemicolon}{\kern0pt}\ \isaconst{gzTh}\ \isabound{X}\ {\isacharbar}{\kern0pt}{\isasymsubseteq}{\isacharbar}{\kern0pt}\ \isabound{{\isasymDelta}}{\isacharsemicolon}{\kern0pt}\ {\isasymAnd}\isabound{i}{\isachardot}{\kern0pt}\ \isaconst{free}\ \isabound{i}\ \isabound{a}\ {\isasymLongrightarrow}\ \isabound{i}\ {\isacharbar}{\kern0pt}{\isasymin}{\isacharbar}{\kern0pt}\ \isabound{X}{\isasymrbrakk}\ {\isasymLongrightarrow}\ \isabound{{\isasymDelta}}\ {\isasymturnstile}\ \isaconst{gz{\isacharunderscore}{\kern0pt}tr}\ \isabound{a}\ \isactrlbold B{\isacharsemicolon}{\kern0pt}\ {\isasymAnd}\isabound{c{\isacharprime}{\kern0pt}}\ \isabound{{\isasymGamma}{\isacharprime}{\kern0pt}}{\isachardot}{\kern0pt}\ {\isasymlbrakk}\isaconst{zf{\isacharunderscore}{\kern0pt}syntax{\isachardot}{\kern0pt}zf{\isacharunderscore}{\kern0pt}axiom}\ {\isasymlbrace}\isaconst{roNot}{\isasymrbrace}\ {\isasymlbrace}\isaconst{roOr}{\isasymrbrace}\ {\isasymlbrace}\isaconst{roEq}{\isasymrbrace}\ {\isadigit{1}}{\isadigit{0}}\ {\isadigit{1}}{\isadigit{1}}\ \isavar{wac}\ \isabound{c{\isacharprime}{\kern0pt}}{\isacharsemicolon}{\kern0pt}\ \isavar{Ax}\ \isabound{c{\isacharprime}{\kern0pt}}{\isacharsemicolon}{\kern0pt}\ \isaconst{zf{\isacharunderscore}{\kern0pt}syntax{\isachardot}{\kern0pt}zz{\isacharunderscore}{\kern0pt}zwf}\ {\isasymlbrace}\isaconst{roNot}{\isasymrbrace}\ {\isasymlbrace}\isaconst{roOr}{\isasymrbrace}\ {\isasymlbrace}\isaconst{roEq}{\isasymrbrace}\ {\isadigit{1}}{\isadigit{0}}\ {\isadigit{1}}{\isadigit{1}}\ \isabound{c{\isacharprime}{\kern0pt}}{\isasymrbrakk}\ {\isasymLongrightarrow}\ \isaconst{gz{\isacharunderscore}{\kern0pt}J}\ \isabound{{\isasymGamma}{\isacharprime}{\kern0pt}}\ \isabound{c{\isacharprime}{\kern0pt}}{\isacharsemicolon}{\kern0pt}\ \isaconst{prf{\isacharunderscore}{\kern0pt}derives{\isachardot}{\kern0pt}valid}\ {\isacharparenleft}{\kern0pt}\isaconst{gz{\isacharunderscore}{\kern0pt}zder}\ \isavar{Dn}\ \isavar{Ax}\ \isavar{wac}{\isacharparenright}{\kern0pt}\ \isavar{P}{\isacharsemicolon}{\kern0pt}\ \isaconst{zf{\isacharunderscore}{\kern0pt}syntax{\isachardot}{\kern0pt}zz{\isacharunderscore}{\kern0pt}zwf{\isacharunderscore}{\kern0pt}prf}\ {\isasymlbrace}\isaconst{roNot}{\isasymrbrace}\ {\isasymlbrace}\isaconst{roOr}{\isasymrbrace}\ {\isasymlbrace}\isaconst{roEq}{\isasymrbrace}\ {\isadigit{1}}{\isadigit{0}}\ {\isadigit{1}}{\isadigit{1}}\ \isavar{P}{\isacharsemicolon}{\kern0pt}\ \isavar{P}\ {\isasymC}{\isasymlbrakk}\isavar{{\isasymGamma}}\ {\isasymturnstile}\ \isavar{c}{\isasymrbrakk}{\isasymrbrakk}\ {\isasymLongrightarrow}\ \isaconst{gz{\isacharunderscore}{\kern0pt}J}\ \isavar{{\isasymGamma}}\ \isavar{c}}%
}%
\SNIP{Hybrids-Paper-Statements:thm:gs-emp-S-0}{%
\isakeywordONE{thm}\isamarkupfalse%
\ gs{\isacharunderscore}{\kern0pt}emp{\isacharunderscore}{\kern0pt}S%
\isanewline%
}%
\SNIP{Hybrids-Paper-Statements:thm:gs-emp-S-1}{%
\isa{\isavar{{\isasymGamma}}\ {\isasymturnstile}\ \isafree{sS}\ \isafree{sEmp}}%
}%
\SNIP{Hybrids-Paper-Statements:thm:gs-emp-nmem-0}{%
\isakeywordONE{thm}\isamarkupfalse%
\ gs{\isacharunderscore}{\kern0pt}emp{\isacharunderscore}{\kern0pt}nmem%
\isanewline%
}%
\SNIP{Hybrids-Paper-Statements:thm:gs-emp-nmem-1}{%
\isa{\isavar{{\isasymGamma}}\ {\isasymturnstile}\ \isafree{sS}\ \isavar{x}\ {\isasymLongrightarrow}\ \isavar{{\isasymGamma}}\ {\isasymturnstile}\ \isactrlbold {\isasymnot}\isafree{sMem}\ \isavar{x}\ \isafree{sEmp}}%
}%
\SNIP{Hybrids-Paper-Statements:thm:gz-strengthen-0}{%
\isakeywordONE{thm}\isamarkupfalse%
\ gz{\isacharunderscore}{\kern0pt}strengthen%
\isanewline%
}%
\SNIP{Hybrids-Paper-Statements:thm:gz-strengthen-1}{%
\isa{{\isasymlbrakk}\isafree{sS}\ {\isacharparenleft}{\kern0pt}\isaconst{trmVar}\ \isavar{j}{\isacharparenright}{\kern0pt}\ {\isasymtriangleright}\ \isavar{{\isasymDelta}}\ {\isasymturnstile}\ \isavar{c}{\isacharsemicolon}{\kern0pt}\ {\isasymnot}\ \isaconst{free}\ \isavar{j}\ \isavar{{\isasymDelta}}{\isacharsemicolon}{\kern0pt}\ {\isasymnot}\ \isaconst{free}\ \isavar{j}\ \isavar{c}{\isacharsemicolon}{\kern0pt}\ \isaconst{wfcW}\ \isafree{W}\ {\isacharparenleft}{\kern0pt}\isafree{sS}\ {\isacharparenleft}{\kern0pt}\isaconst{trmVar}\ \isavar{j}{\isacharparenright}{\kern0pt}\ {\isasymtriangleright}\ \isavar{{\isasymDelta}}{\isacharparenright}{\kern0pt}{\isasymrbrakk}\ {\isasymLongrightarrow}\ \isavar{{\isasymDelta}}\ {\isasymturnstile}\ \isavar{c}}%
}%
\SNIP{Hybrids-Paper-Statements:context:gzaW-acS-0}{%
\isakeywordONE{context}\isamarkupfalse%
\ gzaW{\isacharunderscore}{\kern0pt}acS%
}%
\SNIP{Hybrids-Paper-Statements:thm:gz-ac-inst-0}{%
\isakeywordONE{thm}\isamarkupfalse%
\ gz{\isacharunderscore}{\kern0pt}ac{\isacharunderscore}{\kern0pt}inst%
\isanewline%
}%
\SNIP{Hybrids-Paper-Statements:thm:gz-ac-inst-1}{%
\isa{\isaconst{wfcW}\ \isafree{W}\ \isavar{{\isasymDelta}}\ {\isasymLongrightarrow}\ \isavar{{\isasymDelta}}\ {\isasymturnstile}\ \isaconst{gz{\isacharunderscore}{\kern0pt}ac{\isacharunderscore}{\kern0pt}tau}}%
}%
\SNIP{Hybrids-Paper-Statements:thm:gz-ax-ac-0}{%
\isakeywordONE{thm}\isamarkupfalse%
\ gz{\isacharunderscore}{\kern0pt}ax{\isacharunderscore}{\kern0pt}ac%
\isanewline%
}%
\SNIP{Hybrids-Paper-Statements:thm:gz-ax-ac-1}{%
\isa{\isaconst{gz{\isacharunderscore}{\kern0pt}J}\ \isavar{{\isasymGamma}}\ {\isacharparenleft}{\kern0pt}\isaconst{zf{\isacharunderscore}{\kern0pt}syntax{\isachardot}{\kern0pt}zf{\isacharunderscore}{\kern0pt}ac}\ {\isasymlbrace}\isaconst{roNot}{\isasymrbrace}\ {\isasymlbrace}\isaconst{roOr}{\isasymrbrace}\ {\isasymlbrace}\isaconst{roEq}{\isasymrbrace}\ {\isadigit{1}}{\isadigit{0}}\ {\isadigit{1}}{\isadigit{1}}{\isacharparenright}{\kern0pt}}%
}%
\SNIP{Hybrids-Paper-Statements:context:gzaW-ext-0}{%
\isakeywordONE{context}\isamarkupfalse%
\ gzaW{\isacharunderscore}{\kern0pt}ext%
}%
\SNIP{Hybrids-Paper-Statements:thm:gz-ax-ext-0}{%
\isakeywordONE{thm}\isamarkupfalse%
\ gz{\isacharunderscore}{\kern0pt}ax{\isacharunderscore}{\kern0pt}ext%
\isanewline%
}%
\SNIP{Hybrids-Paper-Statements:thm:gz-ax-ext-1}{%
\isa{\isaconst{gz{\isacharunderscore}{\kern0pt}J}\ \isavar{{\isasymGamma}}\ {\isacharparenleft}{\kern0pt}\isaconst{zf{\isacharunderscore}{\kern0pt}syntax{\isachardot}{\kern0pt}zf{\isacharunderscore}{\kern0pt}ext}\ {\isasymlbrace}\isaconst{roNot}{\isasymrbrace}\ {\isasymlbrace}\isaconst{roOr}{\isasymrbrace}\ {\isasymlbrace}\isaconst{roEq}{\isasymrbrace}\ {\isadigit{1}}{\isadigit{0}}\ {\isadigit{1}}{\isadigit{1}}{\isacharparenright}{\kern0pt}}%
}%
\SNIP{Hybrids-Paper-Statements:context:gzaW-foundS-0}{%
\isakeywordONE{context}\isamarkupfalse%
\ gzaW{\isacharunderscore}{\kern0pt}foundS%
}%
\SNIP{Hybrids-Paper-Statements:thm:gz-ax-found-0}{%
\isakeywordONE{thm}\isamarkupfalse%
\ gz{\isacharunderscore}{\kern0pt}ax{\isacharunderscore}{\kern0pt}found%
\isanewline%
}%
\SNIP{Hybrids-Paper-Statements:thm:gz-ax-found-1}{%
\isa{\isaconst{gz{\isacharunderscore}{\kern0pt}J}\ \isavar{{\isasymGamma}}\ {\isacharparenleft}{\kern0pt}\isaconst{zf{\isacharunderscore}{\kern0pt}syntax{\isachardot}{\kern0pt}zf{\isacharunderscore}{\kern0pt}found}\ {\isasymlbrace}\isaconst{roNot}{\isasymrbrace}\ {\isasymlbrace}\isaconst{roOr}{\isasymrbrace}\ {\isadigit{1}}{\isadigit{0}}\ {\isadigit{1}}{\isadigit{1}}{\isacharparenright}{\kern0pt}}%
}%
\SNIP{Hybrids-Paper-Statements:thm:gz-found-inst-0}{%
\isakeywordONE{thm}\isamarkupfalse%
\ gz{\isacharunderscore}{\kern0pt}found{\isacharunderscore}{\kern0pt}inst%
\isanewline%
}%
\SNIP{Hybrids-Paper-Statements:thm:gz-found-inst-1}{%
\isa{\isaconst{wfcW}\ \isafree{W}\ \isavar{{\isasymDelta}}\ {\isasymLongrightarrow}\ \isavar{{\isasymDelta}}\ {\isasymturnstile}\ \isaconst{gz{\isacharunderscore}{\kern0pt}tr}\ {\isacharparenleft}{\kern0pt}\isaconst{zf{\isacharunderscore}{\kern0pt}syntax{\isachardot}{\kern0pt}zf{\isacharunderscore}{\kern0pt}found}\ {\isasymlbrace}\isaconst{roNot}{\isasymrbrace}\ {\isasymlbrace}\isaconst{roOr}{\isasymrbrace}\ {\isadigit{1}}{\isadigit{0}}\ {\isadigit{1}}{\isadigit{1}}{\isacharparenright}{\kern0pt}}%
}%
\SNIP{Hybrids-Paper-Statements:context:gzaW-inf-0}{%
\isakeywordONE{context}\isamarkupfalse%
\ gzaW{\isacharunderscore}{\kern0pt}inf%
}%
\SNIP{Hybrids-Paper-Statements:thm:gz-ax-inf-0}{%
\isakeywordONE{thm}\isamarkupfalse%
\ gz{\isacharunderscore}{\kern0pt}ax{\isacharunderscore}{\kern0pt}inf%
\isanewline%
}%
\SNIP{Hybrids-Paper-Statements:thm:gz-ax-inf-1}{%
\isa{\isaconst{gz{\isacharunderscore}{\kern0pt}J}\ \isavar{{\isasymGamma}}\ {\isacharparenleft}{\kern0pt}\isaconst{zf{\isacharunderscore}{\kern0pt}syntax{\isachardot}{\kern0pt}zf{\isacharunderscore}{\kern0pt}inf}\ {\isasymlbrace}\isaconst{roNot}{\isasymrbrace}\ {\isasymlbrace}\isaconst{roOr}{\isasymrbrace}\ {\isasymlbrace}\isaconst{roEq}{\isasymrbrace}\ {\isadigit{1}}{\isadigit{0}}\ {\isadigit{1}}{\isadigit{1}}{\isacharparenright}{\kern0pt}}%
}%
\SNIP{Hybrids-Paper-Statements:thm:gz-inf-inst-0}{%
\isakeywordONE{thm}\isamarkupfalse%
\ gz{\isacharunderscore}{\kern0pt}inf{\isacharunderscore}{\kern0pt}inst%
\isanewline%
}%
\SNIP{Hybrids-Paper-Statements:thm:gz-inf-inst-1}{%
\isa{\isaconst{wfcW}\ \isafree{W}\ \isavar{{\isasymDelta}}\ {\isasymLongrightarrow}\ \isavar{{\isasymDelta}}\ {\isasymturnstile}\ \isaconst{gz{\isacharunderscore}{\kern0pt}tr}\ {\isacharparenleft}{\kern0pt}\isaconst{zf{\isacharunderscore}{\kern0pt}syntax{\isachardot}{\kern0pt}zf{\isacharunderscore}{\kern0pt}inf}\ {\isasymlbrace}\isaconst{roNot}{\isasymrbrace}\ {\isasymlbrace}\isaconst{roOr}{\isasymrbrace}\ {\isasymlbrace}\isaconst{roEq}{\isasymrbrace}\ {\isadigit{1}}{\isadigit{0}}\ {\isadigit{1}}{\isadigit{1}}{\isacharparenright}{\kern0pt}}%
}%
\SNIP{Hybrids-Paper-Statements:thm:gza-suc-iff-0}{%
\isakeywordONE{thm}\isamarkupfalse%
\ gza{\isacharunderscore}{\kern0pt}suc{\isacharunderscore}{\kern0pt}iff%
\isanewline%
}%
\SNIP{Hybrids-Paper-Statements:thm:gza-suc-iff-1}{%
\isa{{\isasymlbrakk}\isavar{{\isasymDelta}}\ {\isasymturnstile}\ \isafree{sS}\ \isavar{x}{\isacharsemicolon}{\kern0pt}\ \isavar{{\isasymDelta}}\ {\isasymturnstile}\ \isafree{sS}\ \isavar{z}{\isacharsemicolon}{\kern0pt}\ \isaconst{wfcW}\ \isafree{W}\ \isavar{{\isasymDelta}}{\isasymrbrakk}\ {\isasymLongrightarrow}\ \isavar{{\isasymDelta}}\ {\isasymturnstile}\ \isafree{sMem}\ \isavar{z}\ {\isacharparenleft}{\kern0pt}\isafree{sUni}\ {\isacharparenleft}{\kern0pt}\isafree{sPair}\ \isavar{x}\ {\isacharparenleft}{\kern0pt}\isafree{sPair}\ \isavar{x}\ \isavar{x}{\isacharparenright}{\kern0pt}{\isacharparenright}{\kern0pt}{\isacharparenright}{\kern0pt}\ \isactrlbold {\isasymlongleftrightarrow}\ \isafree{sMem}\ \isavar{z}\ \isavar{x}\ \isactrlbold {\isasymor}\ \isafree{sEq}\ \isavar{z}\ \isavar{x}}%
}%
\SNIP{Hybrids-Paper-Statements:context:gzaW-pair-0}{%
\isakeywordONE{context}\isamarkupfalse%
\ gzaW{\isacharunderscore}{\kern0pt}pair%
}%
\SNIP{Hybrids-Paper-Statements:thm:gz-ax-pair-0}{%
\isakeywordONE{thm}\isamarkupfalse%
\ gz{\isacharunderscore}{\kern0pt}ax{\isacharunderscore}{\kern0pt}pair%
\isanewline%
}%
\SNIP{Hybrids-Paper-Statements:thm:gz-ax-pair-1}{%
\isa{\isaconst{gz{\isacharunderscore}{\kern0pt}J}\ \isavar{{\isasymGamma}}\ {\isacharparenleft}{\kern0pt}\isaconst{zf{\isacharunderscore}{\kern0pt}syntax{\isachardot}{\kern0pt}zf{\isacharunderscore}{\kern0pt}pair}\ {\isasymlbrace}\isaconst{roNot}{\isasymrbrace}\ {\isasymlbrace}\isaconst{roOr}{\isasymrbrace}\ {\isasymlbrace}\isaconst{roEq}{\isasymrbrace}\ {\isadigit{1}}{\isadigit{0}}\ {\isadigit{1}}{\isadigit{1}}{\isacharparenright}{\kern0pt}}%
}%
\SNIP{Hybrids-Paper-Statements:thm:gz-pair-inst-0}{%
\isakeywordONE{thm}\isamarkupfalse%
\ gz{\isacharunderscore}{\kern0pt}pair{\isacharunderscore}{\kern0pt}inst%
\isanewline%
}%
\SNIP{Hybrids-Paper-Statements:thm:gz-pair-inst-1}{%
\isa{\isaconst{wfcW}\ \isafree{W}\ \isavar{{\isasymDelta}}\ {\isasymLongrightarrow}\ \isavar{{\isasymDelta}}\ {\isasymturnstile}\ \isaconst{gz{\isacharunderscore}{\kern0pt}tr}\ {\isacharparenleft}{\kern0pt}\isaconst{zf{\isacharunderscore}{\kern0pt}syntax{\isachardot}{\kern0pt}zf{\isacharunderscore}{\kern0pt}pair}\ {\isasymlbrace}\isaconst{roNot}{\isasymrbrace}\ {\isasymlbrace}\isaconst{roOr}{\isasymrbrace}\ {\isasymlbrace}\isaconst{roEq}{\isasymrbrace}\ {\isadigit{1}}{\isadigit{0}}\ {\isadigit{1}}{\isadigit{1}}{\isacharparenright}{\kern0pt}}%
}%
\SNIP{Hybrids-Paper-Statements:context:gzaW-pow-0}{%
\isakeywordONE{context}\isamarkupfalse%
\ gzaW{\isacharunderscore}{\kern0pt}pow%
}%
\SNIP{Hybrids-Paper-Statements:thm:gz-ax-pow-0}{%
\isakeywordONE{thm}\isamarkupfalse%
\ gz{\isacharunderscore}{\kern0pt}ax{\isacharunderscore}{\kern0pt}pow%
\isanewline%
}%
\SNIP{Hybrids-Paper-Statements:thm:gz-ax-pow-1}{%
\isa{\isaconst{gz{\isacharunderscore}{\kern0pt}J}\ \isavar{{\isasymGamma}}\ {\isacharparenleft}{\kern0pt}\isaconst{zf{\isacharunderscore}{\kern0pt}syntax{\isachardot}{\kern0pt}zf{\isacharunderscore}{\kern0pt}pow}\ {\isasymlbrace}\isaconst{roNot}{\isasymrbrace}\ {\isasymlbrace}\isaconst{roOr}{\isasymrbrace}\ {\isadigit{1}}{\isadigit{0}}\ {\isadigit{1}}{\isadigit{1}}{\isacharparenright}{\kern0pt}}%
}%
\SNIP{Hybrids-Paper-Statements:thm:gz-pow-inst-0}{%
\isakeywordONE{thm}\isamarkupfalse%
\ gz{\isacharunderscore}{\kern0pt}pow{\isacharunderscore}{\kern0pt}inst%
\isanewline%
}%
\SNIP{Hybrids-Paper-Statements:thm:gz-pow-inst-1}{%
\isa{\isaconst{wfcW}\ \isafree{W}\ \isavar{{\isasymDelta}}\ {\isasymLongrightarrow}\ \isavar{{\isasymDelta}}\ {\isasymturnstile}\ \isaconst{gz{\isacharunderscore}{\kern0pt}tr}\ {\isacharparenleft}{\kern0pt}\isaconst{zf{\isacharunderscore}{\kern0pt}syntax{\isachardot}{\kern0pt}zf{\isacharunderscore}{\kern0pt}pow}\ {\isasymlbrace}\isaconst{roNot}{\isasymrbrace}\ {\isasymlbrace}\isaconst{roOr}{\isasymrbrace}\ {\isadigit{1}}{\isadigit{0}}\ {\isadigit{1}}{\isadigit{1}}{\isacharparenright}{\kern0pt}}%
}%
\SNIP{Hybrids-Paper-Statements:thm:gza-sub-TB-0}{%
\isakeywordONE{thm}\isamarkupfalse%
\ gza{\isacharunderscore}{\kern0pt}sub{\isacharunderscore}{\kern0pt}TB%
\isanewline%
}%
\SNIP{Hybrids-Paper-Statements:thm:gza-sub-TB-1}{%
\isa{{\isasymlbrakk}\isaconst{wfcW}\ \isafree{W}\ \isavar{{\isasymDelta}}{\isacharsemicolon}{\kern0pt}\ \isavar{{\isasymDelta}}\ {\isasymturnstile}\ \isafree{sS}\ \isavar{a}{\isacharsemicolon}{\kern0pt}\ \isavar{{\isasymDelta}}\ {\isasymturnstile}\ \isafree{sS}\ \isavar{b}{\isasymrbrakk}\ {\isasymLongrightarrow}\ \isavar{{\isasymDelta}}\ {\isasymturnstile}\ \isaconst{sSub}\ \isavar{a}\ \isavar{b}\ \isactrlbold B}%
}%
\SNIP{Hybrids-Paper-Statements:context:gzfW-core-0}{%
\isakeywordONE{context}\isamarkupfalse%
\ gzfW{\isacharunderscore}{\kern0pt}core%
}%
\SNIP{Hybrids-Paper-Statements:thm:gz-ax-rep-0}{%
\isakeywordONE{thm}\isamarkupfalse%
\ gz{\isacharunderscore}{\kern0pt}ax{\isacharunderscore}{\kern0pt}rep%
\isanewline%
}%
\SNIP{Hybrids-Paper-Statements:thm:gz-ax-rep-1}{%
\isa{\isaconst{zf{\isacharunderscore}{\kern0pt}syntax{\isachardot}{\kern0pt}zz{\isacharunderscore}{\kern0pt}zwf}\ {\isasymlbrace}\isaconst{roNot}{\isasymrbrace}\ {\isasymlbrace}\isaconst{roOr}{\isasymrbrace}\ {\isasymlbrace}\isaconst{roEq}{\isasymrbrace}\ {\isadigit{1}}{\isadigit{0}}\ {\isadigit{1}}{\isadigit{1}}\ {\isacharparenleft}{\kern0pt}\isaconst{zf{\isacharunderscore}{\kern0pt}syntax{\isachardot}{\kern0pt}zf{\isacharunderscore}{\kern0pt}rep}\ {\isasymlbrace}\isaconst{roNot}{\isasymrbrace}\ {\isasymlbrace}\isaconst{roOr}{\isasymrbrace}\ {\isasymlbrace}\isaconst{roEq}{\isasymrbrace}\ {\isadigit{1}}{\isadigit{0}}\ {\isadigit{1}}{\isadigit{1}}\ \isavar{{\isasymphi}}{\isacharparenright}{\kern0pt}\ {\isasymLongrightarrow}\ \isaconst{gz{\isacharunderscore}{\kern0pt}J}\ \isavar{{\isasymGamma}}\ {\isacharparenleft}{\kern0pt}\isaconst{zf{\isacharunderscore}{\kern0pt}syntax{\isachardot}{\kern0pt}zf{\isacharunderscore}{\kern0pt}rep}\ {\isasymlbrace}\isaconst{roNot}{\isasymrbrace}\ {\isasymlbrace}\isaconst{roOr}{\isasymrbrace}\ {\isasymlbrace}\isaconst{roEq}{\isasymrbrace}\ {\isadigit{1}}{\isadigit{0}}\ {\isadigit{1}}{\isadigit{1}}\ \isavar{{\isasymphi}}{\isacharparenright}{\kern0pt}}%
}%
\SNIP{Hybrids-Paper-Statements:thm:gz-ch-inst-ext-0}{%
\isakeywordONE{thm}\isamarkupfalse%
\ gz{\isacharunderscore}{\kern0pt}ch{\isacharunderscore}{\kern0pt}inst{\isacharunderscore}{\kern0pt}ext%
\isanewline%
}%
\SNIP{Hybrids-Paper-Statements:thm:gz-ch-inst-ext-1}{%
\isa{{\isasymlbrakk}\isaconst{wfcW}\ \isafree{W}\ \isavar{{\isasymDelta}}{\isacharsemicolon}{\kern0pt}\ \isavar{{\isasymDelta}}\ {\isasymturnstile}\ \isafree{sS}\ \isavar{u}{\isacharsemicolon}{\kern0pt}\ {\isasymAnd}\isabound{{\isasymDelta}{\isacharprime}{\kern0pt}}\ \isabound{y}{\isachardot}{\kern0pt}\ {\isasymlbrakk}\isaconst{wfcW}\ \isafree{W}\ \isabound{{\isasymDelta}{\isacharprime}{\kern0pt}}{\isacharsemicolon}{\kern0pt}\ {\isasymAnd}\isabound{{\isasymphi}}{\isachardot}{\kern0pt}\ \isavar{{\isasymDelta}}\ {\isasymturnstile}\ \isabound{{\isasymphi}}\ {\isasymLongrightarrow}\ \isabound{{\isasymDelta}{\isacharprime}{\kern0pt}}\ {\isasymturnstile}\ \isabound{{\isasymphi}}{\isacharsemicolon}{\kern0pt}\ \isabound{{\isasymDelta}{\isacharprime}{\kern0pt}}\ {\isasymturnstile}\ \isafree{sS}\ \isabound{y}{\isasymrbrakk}\ {\isasymLongrightarrow}\ \isabound{{\isasymDelta}{\isacharprime}{\kern0pt}}\ {\isasymturnstile}\ \isaconst{gzms}\ {\isacharbrackleft}{\kern0pt}\isavar{u}{\isacharcomma}{\kern0pt}\ \isabound{y}{\isacharbrackright}{\kern0pt}\ {\isasymdownharpoonleft}\ \isavar{{\isasympsi}}\ \isactrlbold B{\isacharsemicolon}{\kern0pt}\ \isavar{{\isasymDelta}}\ {\isasymturnstile}\ \isaconst{gzms}\ {\isacharbrackleft}{\kern0pt}\isavar{u}{\isacharbrackright}{\kern0pt}\ {\isasymdownharpoonleft}\ {\isacharparenleft}{\kern0pt}\isactrlbold {\isasymnot}\isafree{sAll}\ {\isacharparenleft}{\kern0pt}\isactrlbold {\isasymlambda}{\isacharparenleft}{\kern0pt}\isactrlbold {\isasymnot}\isaconst{gzsw}\ {\isasymdownharpoonleft}\ \isavar{{\isasympsi}}{\isacharparenright}{\kern0pt}{\isacharparenright}{\kern0pt}{\isacharparenright}{\kern0pt}{\isasymrbrakk}\ {\isasymLongrightarrow}\ \isavar{{\isasymDelta}}\ {\isasymturnstile}\ \isafree{sS}\ {\isacharparenleft}{\kern0pt}\isafree{sCh}\ {\isacharparenleft}{\kern0pt}\isactrlbold {\isasymlambda}\isaconst{subf{\isacharunderscore}{\kern0pt}lift}\ {\isadigit{0}}\ {\isadigit{1}}\ {\isacharparenleft}{\kern0pt}\isaconst{gzms}\ {\isacharbrackleft}{\kern0pt}\isavar{u}{\isacharbrackright}{\kern0pt}{\isacharparenright}{\kern0pt}\ {\isasymdownharpoonleft}\ \isaconst{gzsw}\ {\isasymdownharpoonleft}\ \isavar{{\isasympsi}}{\isacharparenright}{\kern0pt}{\isacharparenright}{\kern0pt}\isasep\isanewline%
}%
\SNIP{Hybrids-Paper-Statements:thm:gz-ch-inst-ext-2}{%
{\isasymlbrakk}\isaconst{wfcW}\ \isafree{W}\ \isavar{{\isasymDelta}}{\isacharsemicolon}{\kern0pt}\ \isavar{{\isasymDelta}}\ {\isasymturnstile}\ \isafree{sS}\ \isavar{u}{\isacharsemicolon}{\kern0pt}\ {\isasymAnd}\isabound{{\isasymDelta}{\isacharprime}{\kern0pt}}\ \isabound{y}{\isachardot}{\kern0pt}\ {\isasymlbrakk}\isaconst{wfcW}\ \isafree{W}\ \isabound{{\isasymDelta}{\isacharprime}{\kern0pt}}{\isacharsemicolon}{\kern0pt}\ {\isasymAnd}\isabound{{\isasymphi}}{\isachardot}{\kern0pt}\ \isavar{{\isasymDelta}}\ {\isasymturnstile}\ \isabound{{\isasymphi}}\ {\isasymLongrightarrow}\ \isabound{{\isasymDelta}{\isacharprime}{\kern0pt}}\ {\isasymturnstile}\ \isabound{{\isasymphi}}{\isacharsemicolon}{\kern0pt}\ \isabound{{\isasymDelta}{\isacharprime}{\kern0pt}}\ {\isasymturnstile}\ \isafree{sS}\ \isabound{y}{\isasymrbrakk}\ {\isasymLongrightarrow}\ \isabound{{\isasymDelta}{\isacharprime}{\kern0pt}}\ {\isasymturnstile}\ \isaconst{gzms}\ {\isacharbrackleft}{\kern0pt}\isavar{u}{\isacharcomma}{\kern0pt}\ \isabound{y}{\isacharbrackright}{\kern0pt}\ {\isasymdownharpoonleft}\ \isavar{{\isasympsi}}\ \isactrlbold B{\isacharsemicolon}{\kern0pt}\ \isavar{{\isasymDelta}}\ {\isasymturnstile}\ \isaconst{gzms}\ {\isacharbrackleft}{\kern0pt}\isavar{u}{\isacharbrackright}{\kern0pt}\ {\isasymdownharpoonleft}\ {\isacharparenleft}{\kern0pt}\isactrlbold {\isasymnot}\isafree{sAll}\ {\isacharparenleft}{\kern0pt}\isactrlbold {\isasymlambda}{\isacharparenleft}{\kern0pt}\isactrlbold {\isasymnot}\isaconst{gzsw}\ {\isasymdownharpoonleft}\ \isavar{{\isasympsi}}{\isacharparenright}{\kern0pt}{\isacharparenright}{\kern0pt}{\isacharparenright}{\kern0pt}{\isasymrbrakk}\ {\isasymLongrightarrow}\ \isavar{{\isasymDelta}}\ {\isasymturnstile}\ \isaconst{gzms}\ {\isacharbrackleft}{\kern0pt}\isavar{u}{\isacharcomma}{\kern0pt}\ \isafree{sCh}\ {\isacharparenleft}{\kern0pt}\isactrlbold {\isasymlambda}\isaconst{subf{\isacharunderscore}{\kern0pt}lift}\ {\isadigit{0}}\ {\isadigit{1}}\ {\isacharparenleft}{\kern0pt}\isaconst{gzms}\ {\isacharbrackleft}{\kern0pt}\isavar{u}{\isacharbrackright}{\kern0pt}{\isacharparenright}{\kern0pt}\ {\isasymdownharpoonleft}\ \isaconst{gzsw}\ {\isasymdownharpoonleft}\ \isavar{{\isasympsi}}{\isacharparenright}{\kern0pt}{\isacharbrackright}{\kern0pt}\ {\isasymdownharpoonleft}\ \isavar{{\isasympsi}}\isasep\isanewline%
}%
\SNIP{Hybrids-Paper-Statements:thm:gz-ch-inst-ext-3}{%
{\isasymlbrakk}\isaconst{wfcW}\ \isafree{W}\ \isavar{{\isasymDelta}}{\isacharsemicolon}{\kern0pt}\ \isavar{{\isasymDelta}}\ {\isasymturnstile}\ \isafree{sS}\ \isavar{u}{\isacharsemicolon}{\kern0pt}\ {\isasymAnd}\isabound{{\isasymDelta}{\isacharprime}{\kern0pt}}\ \isabound{y}{\isachardot}{\kern0pt}\ {\isasymlbrakk}\isaconst{wfcW}\ \isafree{W}\ \isabound{{\isasymDelta}{\isacharprime}{\kern0pt}}{\isacharsemicolon}{\kern0pt}\ {\isasymAnd}\isabound{{\isasymphi}}{\isachardot}{\kern0pt}\ \isavar{{\isasymDelta}}\ {\isasymturnstile}\ \isabound{{\isasymphi}}\ {\isasymLongrightarrow}\ \isabound{{\isasymDelta}{\isacharprime}{\kern0pt}}\ {\isasymturnstile}\ \isabound{{\isasymphi}}{\isacharsemicolon}{\kern0pt}\ \isabound{{\isasymDelta}{\isacharprime}{\kern0pt}}\ {\isasymturnstile}\ \isafree{sS}\ \isabound{y}{\isasymrbrakk}\ {\isasymLongrightarrow}\ \isabound{{\isasymDelta}{\isacharprime}{\kern0pt}}\ {\isasymturnstile}\ \isaconst{gzms}\ {\isacharbrackleft}{\kern0pt}\isavar{u}{\isacharcomma}{\kern0pt}\ \isabound{y}{\isacharbrackright}{\kern0pt}\ {\isasymdownharpoonleft}\ \isavar{{\isasympsi}}\ \isactrlbold B{\isacharsemicolon}{\kern0pt}\ \isavar{{\isasymDelta}}\ {\isasymturnstile}\ \isaconst{gzms}\ {\isacharbrackleft}{\kern0pt}\isavar{u}{\isacharbrackright}{\kern0pt}\ {\isasymdownharpoonleft}\ {\isacharparenleft}{\kern0pt}\isactrlbold {\isasymnot}\isafree{sAll}\ {\isacharparenleft}{\kern0pt}\isactrlbold {\isasymlambda}{\isacharparenleft}{\kern0pt}\isactrlbold {\isasymnot}\isaconst{gzsw}\ {\isasymdownharpoonleft}\ \isavar{{\isasympsi}}{\isacharparenright}{\kern0pt}{\isacharparenright}{\kern0pt}{\isacharparenright}{\kern0pt}{\isasymrbrakk}\ {\isasymLongrightarrow}\ \isavar{{\isasymDelta}}\ {\isasymturnstile}\ \isafree{sEq}\ {\isacharparenleft}{\kern0pt}{\isacharparenleft}{\kern0pt}\isactrlbold {\isasymlambda}\isafree{sCh}\ {\isacharparenleft}{\kern0pt}\isactrlbold {\isasymlambda}\isaconst{gzsw}\ {\isasymdownharpoonleft}\ \isavar{{\isasympsi}}{\isacharparenright}{\kern0pt}{\isacharparenright}{\kern0pt}\ \isactrlbold {\isasymcdot}\ \isavar{u}{\isacharparenright}{\kern0pt}\ {\isacharparenleft}{\kern0pt}\isafree{sCh}\ {\isacharparenleft}{\kern0pt}\isactrlbold {\isasymlambda}\isaconst{subf{\isacharunderscore}{\kern0pt}lift}\ {\isadigit{0}}\ {\isadigit{1}}\ {\isacharparenleft}{\kern0pt}\isaconst{gzms}\ {\isacharbrackleft}{\kern0pt}\isavar{u}{\isacharbrackright}{\kern0pt}{\isacharparenright}{\kern0pt}\ {\isasymdownharpoonleft}\ \isaconst{gzsw}\ {\isasymdownharpoonleft}\ \isavar{{\isasympsi}}{\isacharparenright}{\kern0pt}{\isacharparenright}{\kern0pt}}%
}%
\SNIP{Hybrids-Paper-Statements:thm:gz-dec-tr-0}{%
\isakeywordONE{thm}\isamarkupfalse%
\ gz{\isacharunderscore}{\kern0pt}dec{\isacharunderscore}{\kern0pt}tr%
\isanewline%
}%
\SNIP{Hybrids-Paper-Statements:thm:gz-dec-tr-1}{%
\isa{{\isasymlbrakk}\isaconst{zf{\isacharunderscore}{\kern0pt}syntax{\isachardot}{\kern0pt}zz{\isacharunderscore}{\kern0pt}zwf}\ {\isasymlbrace}\isaconst{roNot}{\isasymrbrace}\ {\isasymlbrace}\isaconst{roOr}{\isasymrbrace}\ {\isasymlbrace}\isaconst{roEq}{\isasymrbrace}\ {\isadigit{1}}{\isadigit{0}}\ {\isadigit{1}}{\isadigit{1}}\ \isavar{a}{\isacharsemicolon}{\kern0pt}\ \isaconst{wfcW}\ \isafree{W}\ \isavar{{\isasymDelta}}{\isacharsemicolon}{\kern0pt}\ \isaconst{gzTh}\ \isavar{X}\ {\isacharbar}{\kern0pt}{\isasymsubseteq}{\isacharbar}{\kern0pt}\ \isavar{{\isasymDelta}}{\isacharsemicolon}{\kern0pt}\ {\isasymAnd}\isabound{i}{\isachardot}{\kern0pt}\ \isaconst{free}\ \isabound{i}\ \isavar{a}\ {\isasymLongrightarrow}\ \isabound{i}\ {\isacharbar}{\kern0pt}{\isasymin}{\isacharbar}{\kern0pt}\ \isavar{X}{\isasymrbrakk}\ {\isasymLongrightarrow}\ \isavar{{\isasymDelta}}\ {\isasymturnstile}\ \isaconst{gz{\isacharunderscore}{\kern0pt}tr}\ \isavar{a}\ \isactrlbold B}%
}%
\SNIP{Hybrids-Paper-Statements:thm:gz-rep-gate-ext-0}{%
\isakeywordONE{thm}\isamarkupfalse%
\ gz{\isacharunderscore}{\kern0pt}rep{\isacharunderscore}{\kern0pt}gate{\isacharunderscore}{\kern0pt}ext%
\isanewline%
}%
\SNIP{Hybrids-Paper-Statements:thm:gz-rep-gate-ext-1}{%
\isa{{\isasymlbrakk}\isaconst{wfcW}\ \isafree{W}\ \isavar{{\isasymDelta}}{\isacharsemicolon}{\kern0pt}\ \isavar{{\isasymDelta}}\ {\isasymturnstile}\ \isafree{sS}\ \isavar{A}{\isacharsemicolon}{\kern0pt}\ \isafree{W}\ \isavar{{\isasympsi}}{\isacharsemicolon}{\kern0pt}\ {\isasymAnd}\isabound{{\isasymDelta}{\isacharprime}{\kern0pt}}\ \isabound{x}{\isachardot}{\kern0pt}\ {\isasymlbrakk}\isaconst{wfcW}\ \isafree{W}\ \isabound{{\isasymDelta}{\isacharprime}{\kern0pt}}{\isacharsemicolon}{\kern0pt}\ {\isasymAnd}\isabound{{\isasymphi}}{\isachardot}{\kern0pt}\ \isavar{{\isasymDelta}}\ {\isasymturnstile}\ \isabound{{\isasymphi}}\ {\isasymLongrightarrow}\ \isabound{{\isasymDelta}{\isacharprime}{\kern0pt}}\ {\isasymturnstile}\ \isabound{{\isasymphi}}{\isacharsemicolon}{\kern0pt}\ \isabound{{\isasymDelta}{\isacharprime}{\kern0pt}}\ {\isasymturnstile}\ \isafree{sS}\ \isabound{x}{\isasymrbrakk}\ {\isasymLongrightarrow}\ \isabound{{\isasymDelta}{\isacharprime}{\kern0pt}}\ {\isasymturnstile}\ \isaconst{gzms}\ {\isacharbrackleft}{\kern0pt}\isabound{x}{\isacharbrackright}{\kern0pt}\ {\isasymdownharpoonleft}\ {\isacharparenleft}{\kern0pt}\isactrlbold {\isasymnot}\isafree{sAll}\ {\isacharparenleft}{\kern0pt}\isactrlbold {\isasymlambda}{\isacharparenleft}{\kern0pt}\isactrlbold {\isasymnot}\isaconst{gzsw}\ {\isasymdownharpoonleft}\ \isavar{{\isasympsi}}{\isacharparenright}{\kern0pt}{\isacharparenright}{\kern0pt}{\isacharparenright}{\kern0pt}\ \isactrlbold B{\isacharsemicolon}{\kern0pt}\ {\isasymAnd}\isabound{{\isasymDelta}{\isacharprime}{\kern0pt}}\ \isabound{u}\ \isabound{y}{\isachardot}{\kern0pt}\ {\isasymlbrakk}\isaconst{wfcW}\ \isafree{W}\ \isabound{{\isasymDelta}{\isacharprime}{\kern0pt}}{\isacharsemicolon}{\kern0pt}\ {\isasymAnd}\isabound{{\isasymphi}}{\isachardot}{\kern0pt}\ \isavar{{\isasymDelta}}\ {\isasymturnstile}\ \isabound{{\isasymphi}}\ {\isasymLongrightarrow}\ \isabound{{\isasymDelta}{\isacharprime}{\kern0pt}}\ {\isasymturnstile}\ \isabound{{\isasymphi}}{\isacharsemicolon}{\kern0pt}\ \isabound{{\isasymDelta}{\isacharprime}{\kern0pt}}\ {\isasymturnstile}\ \isafree{sS}\ \isabound{u}{\isacharsemicolon}{\kern0pt}\ \isabound{{\isasymDelta}{\isacharprime}{\kern0pt}}\ {\isasymturnstile}\ \isafree{sS}\ \isabound{y}{\isasymrbrakk}\ {\isasymLongrightarrow}\ \isabound{{\isasymDelta}{\isacharprime}{\kern0pt}}\ {\isasymturnstile}\ \isaconst{gzms}\ {\isacharbrackleft}{\kern0pt}\isabound{u}{\isacharcomma}{\kern0pt}\ \isabound{y}{\isacharbrackright}{\kern0pt}\ {\isasymdownharpoonleft}\ \isavar{{\isasympsi}}\ \isactrlbold B{\isasymrbrakk}\ {\isasymLongrightarrow}\ \isavar{{\isasymDelta}}\ {\isasymturnstile}\ \isaconst{sBall}\ {\isacharparenleft}{\kern0pt}\isafree{sSep}\ \isavar{A}\ {\isacharparenleft}{\kern0pt}\isactrlbold {\isasymlambda}{\isacharparenleft}{\kern0pt}\isactrlbold {\isasymnot}\isafree{sAll}\ {\isacharparenleft}{\kern0pt}\isactrlbold {\isasymlambda}{\isacharparenleft}{\kern0pt}\isactrlbold {\isasymnot}\isaconst{gzsw}\ {\isasymdownharpoonleft}\ \isavar{{\isasympsi}}{\isacharparenright}{\kern0pt}{\isacharparenright}{\kern0pt}{\isacharparenright}{\kern0pt}{\isacharparenright}{\kern0pt}{\isacharparenright}{\kern0pt}\ {\isacharparenleft}{\kern0pt}\isactrlbold {\isasymlambda}\isafree{sS}\ {\isacharparenleft}{\kern0pt}{\isacharparenleft}{\kern0pt}{\isasymupharpoonleft}{\isacharparenleft}{\kern0pt}\isactrlbold {\isasymlambda}\isafree{sCh}\ {\isacharparenleft}{\kern0pt}\isactrlbold {\isasymlambda}\isaconst{gzsw}\ {\isasymdownharpoonleft}\ \isavar{{\isasympsi}}{\isacharparenright}{\kern0pt}{\isacharparenright}{\kern0pt}{\isacharparenright}{\kern0pt}\ \isactrlbold {\isasymcdot}\ \isactrlbold v\isactrlsub {\isadigit{0}}{\isacharparenright}{\kern0pt}{\isacharparenright}{\kern0pt}}%
}%
\SNIP{Hybrids-Paper-Statements:thm:gz-rep-inst-ext-0}{%
\isakeywordONE{thm}\isamarkupfalse%
\ gz{\isacharunderscore}{\kern0pt}rep{\isacharunderscore}{\kern0pt}inst{\isacharunderscore}{\kern0pt}ext%
\isanewline%
}%
\SNIP{Hybrids-Paper-Statements:thm:gz-rep-inst-ext-1}{%
\isa{{\isasymlbrakk}\isaconst{wfcW}\ \isafree{W}\ \isavar{{\isasymGamma}}{\isacharsemicolon}{\kern0pt}\ \isafree{W}\ \isavar{{\isasympsi}}{\isacharsemicolon}{\kern0pt}\ {\isasymAnd}\isabound{{\isasymDelta}}\ \isabound{u}\ \isabound{y}{\isachardot}{\kern0pt}\ {\isasymlbrakk}\isaconst{wfcW}\ \isafree{W}\ \isabound{{\isasymDelta}}{\isacharsemicolon}{\kern0pt}\ {\isasymAnd}\isabound{{\isasymphi}}{\isachardot}{\kern0pt}\ \isavar{{\isasymGamma}}\ {\isasymturnstile}\ \isabound{{\isasymphi}}\ {\isasymLongrightarrow}\ \isabound{{\isasymDelta}}\ {\isasymturnstile}\ \isabound{{\isasymphi}}{\isacharsemicolon}{\kern0pt}\ \isabound{{\isasymDelta}}\ {\isasymturnstile}\ \isafree{sS}\ \isabound{u}{\isacharsemicolon}{\kern0pt}\ \isabound{{\isasymDelta}}\ {\isasymturnstile}\ \isafree{sS}\ \isabound{y}{\isasymrbrakk}\ {\isasymLongrightarrow}\ \isabound{{\isasymDelta}}\ {\isasymturnstile}\ \isaconst{gzms}\ {\isacharbrackleft}{\kern0pt}\isabound{u}{\isacharcomma}{\kern0pt}\ \isabound{y}{\isacharbrackright}{\kern0pt}\ {\isasymdownharpoonleft}\ \isavar{{\isasympsi}}\ \isactrlbold B{\isacharsemicolon}{\kern0pt}\ {\isasymAnd}\isabound{{\isasymDelta}}\ \isabound{x}{\isachardot}{\kern0pt}\ {\isasymlbrakk}\isaconst{wfcW}\ \isafree{W}\ \isabound{{\isasymDelta}}{\isacharsemicolon}{\kern0pt}\ {\isasymAnd}\isabound{{\isasymphi}}{\isachardot}{\kern0pt}\ \isavar{{\isasymGamma}}\ {\isasymturnstile}\ \isabound{{\isasymphi}}\ {\isasymLongrightarrow}\ \isabound{{\isasymDelta}}\ {\isasymturnstile}\ \isabound{{\isasymphi}}{\isacharsemicolon}{\kern0pt}\ \isabound{{\isasymDelta}}\ {\isasymturnstile}\ \isafree{sS}\ \isabound{x}{\isasymrbrakk}\ {\isasymLongrightarrow}\ \isabound{{\isasymDelta}}\ {\isasymturnstile}\ \isaconst{gzms}\ {\isacharbrackleft}{\kern0pt}\isabound{x}{\isacharbrackright}{\kern0pt}\ {\isasymdownharpoonleft}\ {\isacharparenleft}{\kern0pt}\isactrlbold {\isasymnot}\isafree{sAll}\ {\isacharparenleft}{\kern0pt}\isactrlbold {\isasymlambda}{\isacharparenleft}{\kern0pt}\isactrlbold {\isasymnot}\isaconst{gzsw}\ {\isasymdownharpoonleft}\ \isavar{{\isasympsi}}{\isacharparenright}{\kern0pt}{\isacharparenright}{\kern0pt}{\isacharparenright}{\kern0pt}\ \isactrlbold B{\isacharsemicolon}{\kern0pt}\ {\isasymAnd}\isabound{{\isasymDelta}}\ \isabound{A}{\isachardot}{\kern0pt}\ {\isasymlbrakk}\isaconst{wfcW}\ \isafree{W}\ \isabound{{\isasymDelta}}{\isacharsemicolon}{\kern0pt}\ {\isasymAnd}\isabound{{\isasymphi}}{\isachardot}{\kern0pt}\ \isavar{{\isasymGamma}}\ {\isasymturnstile}\ \isabound{{\isasymphi}}\ {\isasymLongrightarrow}\ \isabound{{\isasymDelta}}\ {\isasymturnstile}\ \isabound{{\isasymphi}}{\isacharsemicolon}{\kern0pt}\ \isabound{{\isasymDelta}}\ {\isasymturnstile}\ \isafree{sS}\ \isabound{A}{\isasymrbrakk}\ {\isasymLongrightarrow}\ \isabound{{\isasymDelta}}\ {\isasymturnstile}\ \isaconst{gzms}\ {\isacharbrackleft}{\kern0pt}\isabound{A}{\isacharbrackright}{\kern0pt}\ {\isasymdownharpoonleft}\ \isafree{sAll}\ {\isacharparenleft}{\kern0pt}\isactrlbold {\isasymlambda}\isafree{sAll}\ {\isacharparenleft}{\kern0pt}\isactrlbold {\isasymlambda}\isafree{sAll}\ {\isacharparenleft}{\kern0pt}\isactrlbold {\isasymlambda}{\isacharparenleft}{\kern0pt}\isafree{sMem}\ {\isacharparenleft}{\kern0pt}\isaconst{trmVar}\ {\isadigit{2}}{\isacharparenright}{\kern0pt}\ {\isacharparenleft}{\kern0pt}\isaconst{trmVar}\ {\isadigit{3}}{\isacharparenright}{\kern0pt}\ \isactrlbold {\isasymand}\ \isaconst{gzop{\isadigit{2}}}\ {\isadigit{2}}\ {\isadigit{1}}\ {\isadigit{4}}\ \isavar{{\isasympsi}}\ \isactrlbold {\isasymand}\ \isaconst{gzop{\isadigit{2}}}\ {\isadigit{2}}\ {\isadigit{0}}\ {\isadigit{4}}\ \isavar{{\isasympsi}}\ \isactrlbold {\isasymlongrightarrow}\ \isafree{sEq}\ {\isacharparenleft}{\kern0pt}\isaconst{trmVar}\ {\isadigit{1}}{\isacharparenright}{\kern0pt}\ \isactrlbold v\isactrlsub {\isadigit{0}}{\isacharparenright}{\kern0pt}{\isacharparenright}{\kern0pt}{\isacharparenright}{\kern0pt}{\isacharparenright}{\kern0pt}\ \isactrlbold B{\isacharsemicolon}{\kern0pt}\ {\isasymAnd}\isabound{{\isasymDelta}}\ \isabound{y}\ \isabound{B}\ \isabound{A}{\isachardot}{\kern0pt}\ {\isasymlbrakk}\isaconst{wfcW}\ \isafree{W}\ \isabound{{\isasymDelta}}{\isacharsemicolon}{\kern0pt}\ {\isasymAnd}\isabound{{\isasymphi}}{\isachardot}{\kern0pt}\ \isavar{{\isasymGamma}}\ {\isasymturnstile}\ \isabound{{\isasymphi}}\ {\isasymLongrightarrow}\ \isabound{{\isasymDelta}}\ {\isasymturnstile}\ \isabound{{\isasymphi}}{\isacharsemicolon}{\kern0pt}\ \isabound{{\isasymDelta}}\ {\isasymturnstile}\ \isafree{sS}\ \isabound{y}{\isacharsemicolon}{\kern0pt}\ \isabound{{\isasymDelta}}\ {\isasymturnstile}\ \isafree{sS}\ \isabound{B}{\isacharsemicolon}{\kern0pt}\ \isabound{{\isasymDelta}}\ {\isasymturnstile}\ \isafree{sS}\ \isabound{A}{\isasymrbrakk}\ {\isasymLongrightarrow}\ \isabound{{\isasymDelta}}\ {\isasymturnstile}\ \isaconst{gzms}\ {\isacharbrackleft}{\kern0pt}\isabound{y}{\isacharcomma}{\kern0pt}\ \isabound{B}{\isacharcomma}{\kern0pt}\ \isabound{A}{\isacharbrackright}{\kern0pt}\ {\isasymdownharpoonleft}\ {\isacharparenleft}{\kern0pt}\isactrlbold {\isasymnot}\isafree{sAll}\ {\isacharparenleft}{\kern0pt}\isactrlbold {\isasymlambda}{\isacharparenleft}{\kern0pt}\isactrlbold {\isasymnot}{\isacharparenleft}{\kern0pt}\isafree{sMem}\ \isactrlbold v\isactrlsub {\isadigit{0}}\ {\isacharparenleft}{\kern0pt}\isaconst{trmVar}\ {\isadigit{3}}{\isacharparenright}{\kern0pt}\ \isactrlbold {\isasymand}\ \isaconst{gzop{\isadigit{2}}}\ {\isadigit{0}}\ {\isadigit{1}}\ {\isadigit{4}}\ \isavar{{\isasympsi}}{\isacharparenright}{\kern0pt}{\isacharparenright}{\kern0pt}{\isacharparenright}{\kern0pt}{\isacharparenright}{\kern0pt}\ \isactrlbold B{\isacharsemicolon}{\kern0pt}\ {\isasymAnd}\isabound{{\isasymDelta}}\ \isabound{u}\ \isabound{a}\ \isabound{b}{\isachardot}{\kern0pt}\ {\isasymlbrakk}\isaconst{wfcW}\ \isafree{W}\ \isabound{{\isasymDelta}}{\isacharsemicolon}{\kern0pt}\ {\isasymAnd}\isabound{{\isasymphi}}{\isachardot}{\kern0pt}\ \isavar{{\isasymGamma}}\ {\isasymturnstile}\ \isabound{{\isasymphi}}\ {\isasymLongrightarrow}\ \isabound{{\isasymDelta}}\ {\isasymturnstile}\ \isabound{{\isasymphi}}{\isacharsemicolon}{\kern0pt}\ \isabound{{\isasymDelta}}\ {\isasymturnstile}\ \isafree{sS}\ \isabound{u}{\isacharsemicolon}{\kern0pt}\ \isabound{{\isasymDelta}}\ {\isasymturnstile}\ \isafree{sEq}\ \isabound{a}\ \isabound{b}{\isacharsemicolon}{\kern0pt}\ \isabound{{\isasymDelta}}\ {\isasymturnstile}\ \isaconst{gzms}\ {\isacharbrackleft}{\kern0pt}\isabound{u}{\isacharcomma}{\kern0pt}\ \isabound{a}{\isacharbrackright}{\kern0pt}\ {\isasymdownharpoonleft}\ \isavar{{\isasympsi}}{\isasymrbrakk}\ {\isasymLongrightarrow}\ \isabound{{\isasymDelta}}\ {\isasymturnstile}\ \isaconst{gzms}\ {\isacharbrackleft}{\kern0pt}\isabound{u}{\isacharcomma}{\kern0pt}\ \isabound{b}{\isacharbrackright}{\kern0pt}\ {\isasymdownharpoonleft}\ \isavar{{\isasympsi}}{\isasymrbrakk}\ {\isasymLongrightarrow}\ \isavar{{\isasymGamma}}\ {\isasymturnstile}\ \isaconst{gz{\isacharunderscore}{\kern0pt}rep{\isacharunderscore}{\kern0pt}tau}\ \isavar{{\isasympsi}}}%
}%
\SNIP{Hybrids-Paper-Statements:thm:gz-sep-gate-ext-0}{%
\isakeywordONE{thm}\isamarkupfalse%
\ gz{\isacharunderscore}{\kern0pt}sep{\isacharunderscore}{\kern0pt}gate{\isacharunderscore}{\kern0pt}ext%
\isanewline%
}%
\SNIP{Hybrids-Paper-Statements:thm:gz-sep-gate-ext-1}{%
\isa{{\isasymlbrakk}\isaconst{wfcW}\ \isafree{W}\ \isavar{{\isasymDelta}}{\isacharsemicolon}{\kern0pt}\ \isavar{{\isasymDelta}}\ {\isasymturnstile}\ \isafree{sS}\ \isavar{A}{\isacharsemicolon}{\kern0pt}\ \isafree{W}\ \isavar{{\isasympsi}}{\isacharsemicolon}{\kern0pt}\ {\isasymAnd}\isabound{{\isasymDelta}{\isacharprime}{\kern0pt}}\ \isabound{x}{\isachardot}{\kern0pt}\ {\isasymlbrakk}\isaconst{wfcW}\ \isafree{W}\ \isabound{{\isasymDelta}{\isacharprime}{\kern0pt}}{\isacharsemicolon}{\kern0pt}\ {\isasymAnd}\isabound{{\isasymphi}}{\isachardot}{\kern0pt}\ \isavar{{\isasymDelta}}\ {\isasymturnstile}\ \isabound{{\isasymphi}}\ {\isasymLongrightarrow}\ \isabound{{\isasymDelta}{\isacharprime}{\kern0pt}}\ {\isasymturnstile}\ \isabound{{\isasymphi}}{\isacharsemicolon}{\kern0pt}\ \isabound{{\isasymDelta}{\isacharprime}{\kern0pt}}\ {\isasymturnstile}\ \isafree{sS}\ \isabound{x}{\isasymrbrakk}\ {\isasymLongrightarrow}\ \isabound{{\isasymDelta}{\isacharprime}{\kern0pt}}\ {\isasymturnstile}\ \isaconst{gzms}\ {\isacharbrackleft}{\kern0pt}\isabound{x}{\isacharbrackright}{\kern0pt}\ {\isasymdownharpoonleft}\ {\isacharparenleft}{\kern0pt}\isactrlbold {\isasymnot}\isafree{sAll}\ {\isacharparenleft}{\kern0pt}\isactrlbold {\isasymlambda}{\isacharparenleft}{\kern0pt}\isactrlbold {\isasymnot}\isaconst{gzsw}\ {\isasymdownharpoonleft}\ \isavar{{\isasympsi}}{\isacharparenright}{\kern0pt}{\isacharparenright}{\kern0pt}{\isacharparenright}{\kern0pt}\ \isactrlbold B{\isasymrbrakk}\ {\isasymLongrightarrow}\ \isavar{{\isasymDelta}}\ {\isasymturnstile}\ \isaconst{sBall}\ \isavar{A}\ {\isacharparenleft}{\kern0pt}\isactrlbold {\isasymlambda}{\isacharparenleft}{\kern0pt}{\isacharparenleft}{\kern0pt}{\isasymupharpoonleft}{\isacharparenleft}{\kern0pt}\isactrlbold {\isasymlambda}{\isacharparenleft}{\kern0pt}\isactrlbold {\isasymnot}\isafree{sAll}\ {\isacharparenleft}{\kern0pt}\isactrlbold {\isasymlambda}{\isacharparenleft}{\kern0pt}\isactrlbold {\isasymnot}\isaconst{gzsw}\ {\isasymdownharpoonleft}\ \isavar{{\isasympsi}}{\isacharparenright}{\kern0pt}{\isacharparenright}{\kern0pt}{\isacharparenright}{\kern0pt}{\isacharparenright}{\kern0pt}{\isacharparenright}{\kern0pt}\ \isactrlbold {\isasymcdot}\ \isactrlbold v\isactrlsub {\isadigit{0}}\ \isactrlbold B{\isacharparenright}{\kern0pt}{\isacharparenright}{\kern0pt}}%
}%
\SNIP{Hybrids-Paper-Statements:thm:gz-allB-0}{%
\isakeywordONE{thm}\isamarkupfalse%
\ gz{\isacharunderscore}{\kern0pt}allB%
\isanewline%
}%
\SNIP{Hybrids-Paper-Statements:thm:gz-allB-1}{%
\isa{{\isasymlbrakk}\isaconst{wfcW}\ \isafree{W}\ \isavar{{\isasymDelta}}{\isacharsemicolon}{\kern0pt}\ \isafree{W}\ \isavar{b}{\isacharsemicolon}{\kern0pt}\ {\isasymAnd}\isabound{{\isasymDelta}{\isacharprime}{\kern0pt}}\ \isabound{y}{\isachardot}{\kern0pt}\ {\isasymlbrakk}\isaconst{wfcW}\ \isafree{W}\ \isabound{{\isasymDelta}{\isacharprime}{\kern0pt}}{\isacharsemicolon}{\kern0pt}\ {\isasymAnd}\isabound{{\isasymphi}}{\isachardot}{\kern0pt}\ \isavar{{\isasymDelta}}\ {\isasymturnstile}\ \isabound{{\isasymphi}}\ {\isasymLongrightarrow}\ \isabound{{\isasymDelta}{\isacharprime}{\kern0pt}}\ {\isasymturnstile}\ \isabound{{\isasymphi}}{\isacharsemicolon}{\kern0pt}\ \isabound{{\isasymDelta}{\isacharprime}{\kern0pt}}\ {\isasymturnstile}\ \isafree{sS}\ \isabound{y}{\isasymrbrakk}\ {\isasymLongrightarrow}\ \isabound{{\isasymDelta}{\isacharprime}{\kern0pt}}\ {\isasymturnstile}\ \isaconst{gzms}\ {\isacharbrackleft}{\kern0pt}\isabound{y}{\isacharbrackright}{\kern0pt}\ {\isasymdownharpoonleft}\ \isavar{b}\ \isactrlbold B{\isasymrbrakk}\ {\isasymLongrightarrow}\ \isavar{{\isasymDelta}}\ {\isasymturnstile}\ \isafree{sAll}\ {\isacharparenleft}{\kern0pt}\isactrlbold {\isasymlambda}{\isacharparenleft}{\kern0pt}{\isacharparenleft}{\kern0pt}{\isasymupharpoonleft}{\isacharparenleft}{\kern0pt}\isactrlbold {\isasymlambda}\isavar{b}{\isacharparenright}{\kern0pt}{\isacharparenright}{\kern0pt}\ \isactrlbold {\isasymcdot}\ \isactrlbold v\isactrlsub {\isadigit{0}}\ \isactrlbold B{\isacharparenright}{\kern0pt}{\isacharparenright}{\kern0pt}}%
}%
\SNIP{Hybrids-Paper-Statements:thm:gz-ballB-0}{%
\isakeywordONE{thm}\isamarkupfalse%
\ gz{\isacharunderscore}{\kern0pt}ballB%
\isanewline%
}%
\SNIP{Hybrids-Paper-Statements:thm:gz-ballB-1}{%
\isa{{\isasymlbrakk}\isaconst{wfcW}\ \isafree{W}\ \isavar{{\isasymDelta}}{\isacharsemicolon}{\kern0pt}\ \isavar{{\isasymDelta}}\ {\isasymturnstile}\ \isafree{sS}\ \isavar{a}{\isacharsemicolon}{\kern0pt}\ \isafree{W}\ \isavar{b}{\isacharsemicolon}{\kern0pt}\ {\isasymAnd}\isabound{{\isasymDelta}{\isacharprime}{\kern0pt}}\ \isabound{x}{\isachardot}{\kern0pt}\ {\isasymlbrakk}\isaconst{wfcW}\ \isafree{W}\ \isabound{{\isasymDelta}{\isacharprime}{\kern0pt}}{\isacharsemicolon}{\kern0pt}\ {\isasymAnd}\isabound{{\isasymphi}}{\isachardot}{\kern0pt}\ \isavar{{\isasymDelta}}\ {\isasymturnstile}\ \isabound{{\isasymphi}}\ {\isasymLongrightarrow}\ \isabound{{\isasymDelta}{\isacharprime}{\kern0pt}}\ {\isasymturnstile}\ \isabound{{\isasymphi}}{\isacharsemicolon}{\kern0pt}\ \isabound{{\isasymDelta}{\isacharprime}{\kern0pt}}\ {\isasymturnstile}\ \isafree{sS}\ \isabound{x}{\isacharsemicolon}{\kern0pt}\ \isabound{{\isasymDelta}{\isacharprime}{\kern0pt}}\ {\isasymturnstile}\ \isafree{sMem}\ \isabound{x}\ \isavar{a}{\isasymrbrakk}\ {\isasymLongrightarrow}\ \isabound{{\isasymDelta}{\isacharprime}{\kern0pt}}\ {\isasymturnstile}\ \isaconst{gzms}\ {\isacharbrackleft}{\kern0pt}\isabound{x}{\isacharbrackright}{\kern0pt}\ {\isasymdownharpoonleft}\ \isavar{b}\ \isactrlbold B{\isasymrbrakk}\ {\isasymLongrightarrow}\ \isavar{{\isasymDelta}}\ {\isasymturnstile}\ \isaconst{sBall}\ \isavar{a}\ {\isacharparenleft}{\kern0pt}\isactrlbold {\isasymlambda}{\isacharparenleft}{\kern0pt}{\isacharparenleft}{\kern0pt}{\isasymupharpoonleft}{\isacharparenleft}{\kern0pt}\isactrlbold {\isasymlambda}\isavar{b}{\isacharparenright}{\kern0pt}{\isacharparenright}{\kern0pt}\ \isactrlbold {\isasymcdot}\ \isactrlbold v\isactrlsub {\isadigit{0}}\ \isactrlbold B{\isacharparenright}{\kern0pt}{\isacharparenright}{\kern0pt}}%
}%
\SNIP{Hybrids-Paper-Statements:thm:gz-rep-inst-0}{%
\isakeywordONE{thm}\isamarkupfalse%
\ gz{\isacharunderscore}{\kern0pt}rep{\isacharunderscore}{\kern0pt}inst%
\isanewline%
}%
\SNIP{Hybrids-Paper-Statements:thm:gz-rep-inst-1}{%
\isa{{\isasymlbrakk}\isaconst{wfcW}\ \isafree{W}\ \isavar{{\isasymGamma}}{\isacharsemicolon}{\kern0pt}\ \isaconst{pure{\isacharunderscore}{\kern0pt}fm}\ {\isacharparenleft}{\kern0pt}\isaconst{Suc}\ {\isacharparenleft}{\kern0pt}\isaconst{Suc}\ \isavar{k}{\isacharparenright}{\kern0pt}{\isacharparenright}{\kern0pt}\ \isavar{{\isasympsi}}{\isacharsemicolon}{\kern0pt}\ {\isasymAnd}\isabound{i}{\isachardot}{\kern0pt}\ \isabound{i}\ {\isacharless}{\kern0pt}\ \isavar{k}\ {\isasymLongrightarrow}\ \isafree{sS}\ {\isacharparenleft}{\kern0pt}\isaconst{trmVar}\ \isabound{i}{\isacharparenright}{\kern0pt}\ {\isacharbar}{\kern0pt}{\isasymin}{\isacharbar}{\kern0pt}\ \isavar{{\isasymGamma}}{\isasymrbrakk}\ {\isasymLongrightarrow}\ \isavar{{\isasymGamma}}\ {\isasymturnstile}\ \isaconst{gz{\isacharunderscore}{\kern0pt}rep{\isacharunderscore}{\kern0pt}tau}\ \isavar{{\isasympsi}}}%
}%
\SNIP{Hybrids-Paper-Statements:thm:gz-sepD-0}{%
\isakeywordONE{thm}\isamarkupfalse%
\ gz{\isacharunderscore}{\kern0pt}sepD%
\isanewline%
}%
\SNIP{Hybrids-Paper-Statements:thm:gz-sepD-1}{%
\isa{{\isasymlbrakk}\isavar{{\isasymDelta}}\ {\isasymturnstile}\ \isafree{sS}\ \isavar{A}{\isacharsemicolon}{\kern0pt}\ \isavar{{\isasymDelta}}\ {\isasymturnstile}\ \isaconst{sBall}\ \isavar{A}\ {\isacharparenleft}{\kern0pt}\isactrlbold {\isasymlambda}{\isacharparenleft}{\kern0pt}{\isacharparenleft}{\kern0pt}{\isasymupharpoonleft}{\isacharparenleft}{\kern0pt}\isactrlbold {\isasymlambda}\isavar{b}{\isacharparenright}{\kern0pt}{\isacharparenright}{\kern0pt}\ \isactrlbold {\isasymcdot}\ \isactrlbold v\isactrlsub {\isadigit{0}}\ \isactrlbold B{\isacharparenright}{\kern0pt}{\isacharparenright}{\kern0pt}{\isacharsemicolon}{\kern0pt}\ \isavar{{\isasymDelta}}\ {\isasymturnstile}\ \isafree{sMem}\ \isavar{x}\ {\isacharparenleft}{\kern0pt}\isafree{sSep}\ \isavar{A}\ {\isacharparenleft}{\kern0pt}\isactrlbold {\isasymlambda}\isavar{b}{\isacharparenright}{\kern0pt}{\isacharparenright}{\kern0pt}{\isacharsemicolon}{\kern0pt}\ \isavar{{\isasymDelta}}\ {\isasymturnstile}\ \isafree{sS}\ \isavar{x}{\isasymrbrakk}\ {\isasymLongrightarrow}\ \isavar{{\isasymDelta}}\ {\isasymturnstile}\ \isafree{sMem}\ \isavar{x}\ \isavar{A}\isasep\isanewline%
}%
\SNIP{Hybrids-Paper-Statements:thm:gz-sepD-2}{%
{\isasymlbrakk}\isavar{{\isasymDelta}}\ {\isasymturnstile}\ \isafree{sS}\ \isavar{A}{\isacharsemicolon}{\kern0pt}\ \isavar{{\isasymDelta}}\ {\isasymturnstile}\ \isaconst{sBall}\ \isavar{A}\ {\isacharparenleft}{\kern0pt}\isactrlbold {\isasymlambda}{\isacharparenleft}{\kern0pt}{\isacharparenleft}{\kern0pt}{\isasymupharpoonleft}{\isacharparenleft}{\kern0pt}\isactrlbold {\isasymlambda}\isavar{b}{\isacharparenright}{\kern0pt}{\isacharparenright}{\kern0pt}\ \isactrlbold {\isasymcdot}\ \isactrlbold v\isactrlsub {\isadigit{0}}\ \isactrlbold B{\isacharparenright}{\kern0pt}{\isacharparenright}{\kern0pt}{\isacharsemicolon}{\kern0pt}\ \isavar{{\isasymDelta}}\ {\isasymturnstile}\ \isafree{sMem}\ \isavar{x}\ {\isacharparenleft}{\kern0pt}\isafree{sSep}\ \isavar{A}\ {\isacharparenleft}{\kern0pt}\isactrlbold {\isasymlambda}\isavar{b}{\isacharparenright}{\kern0pt}{\isacharparenright}{\kern0pt}{\isacharsemicolon}{\kern0pt}\ \isavar{{\isasymDelta}}\ {\isasymturnstile}\ \isafree{sS}\ \isavar{x}{\isasymrbrakk}\ {\isasymLongrightarrow}\ \isavar{{\isasymDelta}}\ {\isasymturnstile}\ \isaconst{gzms}\ {\isacharbrackleft}{\kern0pt}\isavar{x}{\isacharbrackright}{\kern0pt}\ {\isasymdownharpoonleft}\ \isavar{b}}%
}%
\SNIP{Hybrids-Paper-Statements:thm:gz-sepI-0}{%
\isakeywordONE{thm}\isamarkupfalse%
\ gz{\isacharunderscore}{\kern0pt}sepI%
\isanewline%
}%
\SNIP{Hybrids-Paper-Statements:thm:gz-sepI-1}{%
\isa{{\isasymlbrakk}\isavar{{\isasymDelta}}\ {\isasymturnstile}\ \isafree{sS}\ \isavar{A}{\isacharsemicolon}{\kern0pt}\ \isavar{{\isasymDelta}}\ {\isasymturnstile}\ \isaconst{sBall}\ \isavar{A}\ {\isacharparenleft}{\kern0pt}\isactrlbold {\isasymlambda}{\isacharparenleft}{\kern0pt}{\isacharparenleft}{\kern0pt}{\isasymupharpoonleft}{\isacharparenleft}{\kern0pt}\isactrlbold {\isasymlambda}\isavar{b}{\isacharparenright}{\kern0pt}{\isacharparenright}{\kern0pt}\ \isactrlbold {\isasymcdot}\ \isactrlbold v\isactrlsub {\isadigit{0}}\ \isactrlbold B{\isacharparenright}{\kern0pt}{\isacharparenright}{\kern0pt}{\isacharsemicolon}{\kern0pt}\ \isavar{{\isasymDelta}}\ {\isasymturnstile}\ \isafree{sMem}\ \isavar{x}\ \isavar{A}{\isacharsemicolon}{\kern0pt}\ \isavar{{\isasymDelta}}\ {\isasymturnstile}\ \isaconst{gzms}\ {\isacharbrackleft}{\kern0pt}\isavar{x}{\isacharbrackright}{\kern0pt}\ {\isasymdownharpoonleft}\ \isavar{b}{\isacharsemicolon}{\kern0pt}\ \isavar{{\isasymDelta}}\ {\isasymturnstile}\ \isafree{sS}\ \isavar{x}{\isasymrbrakk}\ {\isasymLongrightarrow}\ \isavar{{\isasymDelta}}\ {\isasymturnstile}\ \isafree{sMem}\ \isavar{x}\ {\isacharparenleft}{\kern0pt}\isafree{sSep}\ \isavar{A}\ {\isacharparenleft}{\kern0pt}\isactrlbold {\isasymlambda}\isavar{b}{\isacharparenright}{\kern0pt}{\isacharparenright}{\kern0pt}}%
}%
\SNIP{Hybrids-Paper-Statements:context:gzaW-sep-0}{%
\isakeywordONE{context}\isamarkupfalse%
\ gzaW{\isacharunderscore}{\kern0pt}sep%
}%
\SNIP{Hybrids-Paper-Statements:thm:gz-ax-sep-0}{%
\isakeywordONE{thm}\isamarkupfalse%
\ gz{\isacharunderscore}{\kern0pt}ax{\isacharunderscore}{\kern0pt}sep%
\isanewline%
}%
\SNIP{Hybrids-Paper-Statements:thm:gz-ax-sep-1}{%
\isa{\isaconst{zf{\isacharunderscore}{\kern0pt}syntax{\isachardot}{\kern0pt}zz{\isacharunderscore}{\kern0pt}zwf}\ {\isasymlbrace}\isaconst{roNot}{\isasymrbrace}\ {\isasymlbrace}\isaconst{roOr}{\isasymrbrace}\ {\isasymlbrace}\isaconst{roEq}{\isasymrbrace}\ {\isadigit{1}}{\isadigit{0}}\ {\isadigit{1}}{\isadigit{1}}\ {\isacharparenleft}{\kern0pt}\isaconst{zf{\isacharunderscore}{\kern0pt}syntax{\isachardot}{\kern0pt}zf{\isacharunderscore}{\kern0pt}sep}\ {\isasymlbrace}\isaconst{roNot}{\isasymrbrace}\ {\isasymlbrace}\isaconst{roOr}{\isasymrbrace}\ {\isadigit{1}}{\isadigit{0}}\ {\isadigit{1}}{\isadigit{1}}\ \isavar{{\isasymphi}}{\isacharparenright}{\kern0pt}\ {\isasymLongrightarrow}\ \isaconst{gz{\isacharunderscore}{\kern0pt}J}\ \isavar{{\isasymGamma}}\ {\isacharparenleft}{\kern0pt}\isaconst{zf{\isacharunderscore}{\kern0pt}syntax{\isachardot}{\kern0pt}zf{\isacharunderscore}{\kern0pt}sep}\ {\isasymlbrace}\isaconst{roNot}{\isasymrbrace}\ {\isasymlbrace}\isaconst{roOr}{\isasymrbrace}\ {\isadigit{1}}{\isadigit{0}}\ {\isadigit{1}}{\isadigit{1}}\ \isavar{{\isasymphi}}{\isacharparenright}{\kern0pt}}%
}%
\SNIP{Hybrids-Paper-Statements:context:gzaW-union-0}{%
\isakeywordONE{context}\isamarkupfalse%
\ gzaW{\isacharunderscore}{\kern0pt}union%
}%
\SNIP{Hybrids-Paper-Statements:thm:gz-ax-union-0}{%
\isakeywordONE{thm}\isamarkupfalse%
\ gz{\isacharunderscore}{\kern0pt}ax{\isacharunderscore}{\kern0pt}union%
\isanewline%
}%
\SNIP{Hybrids-Paper-Statements:thm:gz-ax-union-1}{%
\isa{\isaconst{gz{\isacharunderscore}{\kern0pt}J}\ \isavar{{\isasymGamma}}\ {\isacharparenleft}{\kern0pt}\isaconst{zf{\isacharunderscore}{\kern0pt}syntax{\isachardot}{\kern0pt}zf{\isacharunderscore}{\kern0pt}union}\ {\isasymlbrace}\isaconst{roNot}{\isasymrbrace}\ {\isasymlbrace}\isaconst{roOr}{\isasymrbrace}\ {\isadigit{1}}{\isadigit{0}}\ {\isadigit{1}}{\isadigit{1}}{\isacharparenright}{\kern0pt}}%
}%
\SNIP{Hybrids-Paper-Statements:thm:gz-union-inst-0}{%
\isakeywordONE{thm}\isamarkupfalse%
\ gz{\isacharunderscore}{\kern0pt}union{\isacharunderscore}{\kern0pt}inst%
\isanewline%
}%
\SNIP{Hybrids-Paper-Statements:thm:gz-union-inst-1}{%
\isa{\isaconst{wfcW}\ \isafree{W}\ \isavar{{\isasymDelta}}\ {\isasymLongrightarrow}\ \isavar{{\isasymDelta}}\ {\isasymturnstile}\ \isaconst{gz{\isacharunderscore}{\kern0pt}tr}\ {\isacharparenleft}{\kern0pt}\isaconst{zf{\isacharunderscore}{\kern0pt}syntax{\isachardot}{\kern0pt}zf{\isacharunderscore}{\kern0pt}union}\ {\isasymlbrace}\isaconst{roNot}{\isasymrbrace}\ {\isasymlbrace}\isaconst{roOr}{\isasymrbrace}\ {\isadigit{1}}{\isadigit{0}}\ {\isadigit{1}}{\isadigit{1}}{\isacharparenright}{\kern0pt}}%
}%
\SNIP{Hybrids-Paper-Statements:context:gzfW-0}{%
\isakeywordONE{context}\isamarkupfalse%
\ gzfW%
}%
\SNIP{Hybrids-Paper-Statements:thm:gz-case-ax-0}{%
\isakeywordONE{thm}\isamarkupfalse%
\ gz{\isacharunderscore}{\kern0pt}case{\isacharunderscore}{\kern0pt}ax%
\isanewline%
}%
\SNIP{Hybrids-Paper-Statements:thm:gz-case-ax-1}{%
\isa{{\isasymlbrakk}\isaconst{zf{\isacharunderscore}{\kern0pt}syntax{\isachardot}{\kern0pt}zf{\isacharunderscore}{\kern0pt}axiom}\ {\isasymlbrace}\isaconst{roNot}{\isasymrbrace}\ {\isasymlbrace}\isaconst{roOr}{\isasymrbrace}\ {\isasymlbrace}\isaconst{roEq}{\isasymrbrace}\ {\isadigit{1}}{\isadigit{0}}\ {\isadigit{1}}{\isadigit{1}}\ \isavar{b}\ \isavar{a}{\isacharsemicolon}{\kern0pt}\ \isaconst{zf{\isacharunderscore}{\kern0pt}syntax{\isachardot}{\kern0pt}zz{\isacharunderscore}{\kern0pt}zwf}\ {\isasymlbrace}\isaconst{roNot}{\isasymrbrace}\ {\isasymlbrace}\isaconst{roOr}{\isasymrbrace}\ {\isasymlbrace}\isaconst{roEq}{\isasymrbrace}\ {\isadigit{1}}{\isadigit{0}}\ {\isadigit{1}}{\isadigit{1}}\ \isavar{a}{\isasymrbrakk}\ {\isasymLongrightarrow}\ \isaconst{gz{\isacharunderscore}{\kern0pt}J}\ \isavar{{\isasymGamma}}\ \isavar{a}}%
}%
\SNIP{Hybrids-Paper-Statements:thm:gz-zf-consistency-transfer-0}{%
\isakeywordONE{thm}\isamarkupfalse%
\ gz{\isacharunderscore}{\kern0pt}zf{\isacharunderscore}{\kern0pt}consistency{\isacharunderscore}{\kern0pt}transfer%
\isanewline%
}%
\SNIP{Hybrids-Paper-Statements:thm:gz-zf-consistency-transfer-1}{%
\isa{{\isasymlbrakk}\isaconst{prf{\isacharunderscore}{\kern0pt}derives{\isachardot}{\kern0pt}valid}\ {\isacharparenleft}{\kern0pt}\isaconst{zf{\isacharunderscore}{\kern0pt}syntax{\isachardot}{\kern0pt}derives}\ {\isasymlbrace}\isaconst{roNot}{\isasymrbrace}\ {\isasymlbrace}\isaconst{roOr}{\isasymrbrace}\ {\isasymlbrace}\isaconst{roEq}{\isasymrbrace}\ {\isadigit{1}}{\isadigit{0}}\ {\isadigit{1}}{\isadigit{1}}\ \isavar{wac}{\isacharparenright}{\kern0pt}\ \isavar{P}{\isacharsemicolon}{\kern0pt}\ \isaconst{zf{\isacharunderscore}{\kern0pt}syntax{\isachardot}{\kern0pt}zz{\isacharunderscore}{\kern0pt}zwf{\isacharunderscore}{\kern0pt}prf}\ {\isasymlbrace}\isaconst{roNot}{\isasymrbrace}\ {\isasymlbrace}\isaconst{roOr}{\isasymrbrace}\ {\isasymlbrace}\isaconst{roEq}{\isasymrbrace}\ {\isadigit{1}}{\isadigit{0}}\ {\isadigit{1}}{\isadigit{1}}\ \isavar{P}{\isacharsemicolon}{\kern0pt}\ \isavar{P}\ {\isasymC}{\isasymlbrakk}{\isacharbraceleft}{\kern0pt}{\isacharbar}{\kern0pt}{\isacharbar}{\kern0pt}{\isacharbraceright}{\kern0pt}\ {\isasymturnstile}\ \isactrlbold {\isasymnot}\isactrlbold v\isactrlsub {\isadigit{0}}\ \isactrlbold {\isacharequal}{\kern0pt}\ \isactrlbold v\isactrlsub {\isadigit{0}}{\isasymrbrakk}{\isasymrbrakk}\ {\isasymLongrightarrow}\ {\isacharbraceleft}{\kern0pt}{\isacharbar}{\kern0pt}{\isacharbar}{\kern0pt}{\isacharbraceright}{\kern0pt}\ {\isasymturnstile}\ \isactrlbold {\isadigit{0}}\ \isactrlbold {\isacharequal}{\kern0pt}\ \isactrlbold {\isadigit{1}}}%
}%
\SNIP{Hybrids-Paper-Statements:thm:gz-zf-embed-closed-0}{%
\isakeywordONE{thm}\isamarkupfalse%
\ gz{\isacharunderscore}{\kern0pt}zf{\isacharunderscore}{\kern0pt}embed{\isacharunderscore}{\kern0pt}closed%
\isanewline%
}%
\SNIP{Hybrids-Paper-Statements:thm:gz-zf-embed-closed-1}{%
\isa{{\isasymlbrakk}\isaconst{prf{\isacharunderscore}{\kern0pt}derives{\isachardot}{\kern0pt}valid}\ {\isacharparenleft}{\kern0pt}\isaconst{zf{\isacharunderscore}{\kern0pt}syntax{\isachardot}{\kern0pt}derives}\ {\isasymlbrace}\isaconst{roNot}{\isasymrbrace}\ {\isasymlbrace}\isaconst{roOr}{\isasymrbrace}\ {\isasymlbrace}\isaconst{roEq}{\isasymrbrace}\ {\isadigit{1}}{\isadigit{0}}\ {\isadigit{1}}{\isadigit{1}}\ \isavar{wac}{\isacharparenright}{\kern0pt}\ \isavar{P}{\isacharsemicolon}{\kern0pt}\ \isaconst{zf{\isacharunderscore}{\kern0pt}syntax{\isachardot}{\kern0pt}zz{\isacharunderscore}{\kern0pt}zwf{\isacharunderscore}{\kern0pt}prf}\ {\isasymlbrace}\isaconst{roNot}{\isasymrbrace}\ {\isasymlbrace}\isaconst{roOr}{\isasymrbrace}\ {\isasymlbrace}\isaconst{roEq}{\isasymrbrace}\ {\isadigit{1}}{\isadigit{0}}\ {\isadigit{1}}{\isadigit{1}}\ \isavar{P}{\isacharsemicolon}{\kern0pt}\ \isavar{P}\ {\isasymC}{\isasymlbrakk}{\isacharbraceleft}{\kern0pt}{\isacharbar}{\kern0pt}{\isacharbar}{\kern0pt}{\isacharbraceright}{\kern0pt}\ {\isasymturnstile}\ \isavar{c}{\isasymrbrakk}{\isacharsemicolon}{\kern0pt}\ {\isasymAnd}\isabound{i}{\isachardot}{\kern0pt}\ {\isasymnot}\ \isaconst{free}\ \isabound{i}\ \isavar{c}{\isasymrbrakk}\ {\isasymLongrightarrow}\ {\isacharbraceleft}{\kern0pt}{\isacharbar}{\kern0pt}{\isacharbar}{\kern0pt}{\isacharbraceright}{\kern0pt}\ {\isasymturnstile}\ \isaconst{gz{\isacharunderscore}{\kern0pt}tr}\ \isavar{c}}%
}%
\SNIP{Hybrids-Paper-Statements:thm:gz-zf-embed-0}{%
\isakeywordONE{thm}\isamarkupfalse%
\ gz{\isacharunderscore}{\kern0pt}zf{\isacharunderscore}{\kern0pt}embed%
\isanewline%
}%
\SNIP{Hybrids-Paper-Statements:thm:gz-zf-embed-1}{%
\isa{{\isasymlbrakk}\isaconst{prf{\isacharunderscore}{\kern0pt}derives{\isachardot}{\kern0pt}valid}\ {\isacharparenleft}{\kern0pt}\isaconst{zf{\isacharunderscore}{\kern0pt}syntax{\isachardot}{\kern0pt}derives}\ {\isasymlbrace}\isaconst{roNot}{\isasymrbrace}\ {\isasymlbrace}\isaconst{roOr}{\isasymrbrace}\ {\isasymlbrace}\isaconst{roEq}{\isasymrbrace}\ {\isadigit{1}}{\isadigit{0}}\ {\isadigit{1}}{\isadigit{1}}\ \isavar{wac}{\isacharparenright}{\kern0pt}\ \isavar{P}{\isacharsemicolon}{\kern0pt}\ \isaconst{zf{\isacharunderscore}{\kern0pt}syntax{\isachardot}{\kern0pt}zz{\isacharunderscore}{\kern0pt}zwf{\isacharunderscore}{\kern0pt}prf}\ {\isasymlbrace}\isaconst{roNot}{\isasymrbrace}\ {\isasymlbrace}\isaconst{roOr}{\isasymrbrace}\ {\isasymlbrace}\isaconst{roEq}{\isasymrbrace}\ {\isadigit{1}}{\isadigit{0}}\ {\isadigit{1}}{\isadigit{1}}\ \isavar{P}{\isacharsemicolon}{\kern0pt}\ \isavar{P}\ {\isasymC}{\isasymlbrakk}\isavar{{\isasymGamma}}\ {\isasymturnstile}\ \isavar{c}{\isasymrbrakk}{\isasymrbrakk}\ {\isasymLongrightarrow}\ \isaconst{gz{\isacharunderscore}{\kern0pt}J}\ \isavar{{\isasymGamma}}\ \isavar{c}}%
}%
\SNIP{Hybrids-Paper-Statements:thm:gz-zf-embed-unf-0}{%
\isakeywordONE{thm}\isamarkupfalse%
\ gz{\isacharunderscore}{\kern0pt}zf{\isacharunderscore}{\kern0pt}embed{\isacharunderscore}{\kern0pt}unf%
\isanewline%
}%
\SNIP{Hybrids-Paper-Statements:thm:gz-zf-embed-unf-1}{%
\isa{{\isasymlbrakk}\isaconst{prf{\isacharunderscore}{\kern0pt}derives{\isachardot}{\kern0pt}valid}\ {\isacharparenleft}{\kern0pt}\isaconst{zf{\isacharunderscore}{\kern0pt}syntax{\isachardot}{\kern0pt}derives}\ {\isasymlbrace}\isaconst{roNot}{\isasymrbrace}\ {\isasymlbrace}\isaconst{roOr}{\isasymrbrace}\ {\isasymlbrace}\isaconst{roEq}{\isasymrbrace}\ {\isadigit{1}}{\isadigit{0}}\ {\isadigit{1}}{\isadigit{1}}\ \isavar{wac}{\isacharparenright}{\kern0pt}\ \isavar{P}{\isacharsemicolon}{\kern0pt}\ \isaconst{zf{\isacharunderscore}{\kern0pt}syntax{\isachardot}{\kern0pt}zz{\isacharunderscore}{\kern0pt}zwf{\isacharunderscore}{\kern0pt}prf}\ {\isasymlbrace}\isaconst{roNot}{\isasymrbrace}\ {\isasymlbrace}\isaconst{roOr}{\isasymrbrace}\ {\isasymlbrace}\isaconst{roEq}{\isasymrbrace}\ {\isadigit{1}}{\isadigit{0}}\ {\isadigit{1}}{\isadigit{1}}\ \isavar{P}{\isacharsemicolon}{\kern0pt}\ \isavar{P}\ {\isasymC}{\isasymlbrakk}\isavar{{\isasymGamma}}\ {\isasymturnstile}\ \isavar{c}{\isasymrbrakk}{\isacharsemicolon}{\kern0pt}\ {\isasymAnd}\isabound{i}{\isachardot}{\kern0pt}\ \isaconst{free}\ \isabound{i}\ \isavar{{\isasymGamma}}\ {\isasymLongrightarrow}\ \isabound{i}\ {\isacharbar}{\kern0pt}{\isasymin}{\isacharbar}{\kern0pt}\ \isavar{X}{\isacharsemicolon}{\kern0pt}\ {\isasymAnd}\isabound{i}{\isachardot}{\kern0pt}\ \isaconst{free}\ \isabound{i}\ \isavar{c}\ {\isasymLongrightarrow}\ \isabound{i}\ {\isacharbar}{\kern0pt}{\isasymin}{\isacharbar}{\kern0pt}\ \isavar{X}{\isasymrbrakk}\ {\isasymLongrightarrow}\ \isaconst{gzTh}\ \isavar{X}\ {\isacharbar}{\kern0pt}{\isasymunion}{\isacharbar}{\kern0pt}\ \isaconst{gz{\isacharunderscore}{\kern0pt}tr}\ {\isacharbar}{\kern0pt}{\isacharbackquote}{\kern0pt}{\isacharbar}{\kern0pt}\ \isavar{{\isasymGamma}}\ {\isasymturnstile}\ \isaconst{gz{\isacharunderscore}{\kern0pt}tr}\ \isavar{c}}%
}%
\SNIP{Hybrids-Paper-Statements:thm:gzfW-D-sati-0}{%
\isakeywordONE{thm}\isamarkupfalse%
\ gzfW{\isacharunderscore}{\kern0pt}D{\isacharunderscore}{\kern0pt}sati%
\isanewline%
}%
\SNIP{Hybrids-Paper-Statements:thm:gzfW-D-sati-1}{%
\isa{\isaconst{gzfW{\isacharunderscore}{\kern0pt}D}\ \isafree{sS}\ \isafree{sEq}\ \isafree{sMem}\ \isafree{sAll}\ \isafree{W}\ \isafree{HS}\ {\isacharparenleft}{\kern0pt}{\isasymturnstile}{\isacharparenright}{\kern0pt}\ \isafree{sEmp}\ \isafree{sPair}\ \isafree{sUni}\ \isafree{sPow}\ \isafree{sSep}\ \isafree{sRep}\ \isafree{sCh}\ \isafree{sOmg}\ {\isacharparenleft}{\kern0pt}{\isasymlambda}{\isacharunderscore}{\kern0pt}{\isachardot}{\kern0pt}\ \isaconst{True}{\isacharparenright}{\kern0pt}}%
}%
\SNIP{Hybrids-Paper-Statements:context:gzfW-fin-0}{%
\isakeywordONE{context}\isamarkupfalse%
\ gzfW{\isacharunderscore}{\kern0pt}fin%
}%
\SNIP{Hybrids-Paper-Statements:thm:gz-case-ax-fin-0}{%
\isakeywordONE{thm}\isamarkupfalse%
\ gz{\isacharunderscore}{\kern0pt}case{\isacharunderscore}{\kern0pt}ax{\isacharunderscore}{\kern0pt}fin%
\isanewline%
}%
\SNIP{Hybrids-Paper-Statements:thm:gz-case-ax-fin-1}{%
\isa{{\isasymlbrakk}\isaconst{zf{\isacharunderscore}{\kern0pt}syntax{\isachardot}{\kern0pt}zf{\isacharunderscore}{\kern0pt}axiom}\ {\isasymlbrace}\isaconst{roNot}{\isasymrbrace}\ {\isasymlbrace}\isaconst{roOr}{\isasymrbrace}\ {\isasymlbrace}\isaconst{roEq}{\isasymrbrace}\ {\isadigit{1}}{\isadigit{0}}\ {\isadigit{1}}{\isadigit{1}}\ \isavar{b}\ \isavar{a}{\isacharsemicolon}{\kern0pt}\ \isavar{a}\ {\isasymnoteq}\ \isaconst{zf{\isacharunderscore}{\kern0pt}syntax{\isachardot}{\kern0pt}zf{\isacharunderscore}{\kern0pt}inf}\ {\isasymlbrace}\isaconst{roNot}{\isasymrbrace}\ {\isasymlbrace}\isaconst{roOr}{\isasymrbrace}\ {\isasymlbrace}\isaconst{roEq}{\isasymrbrace}\ {\isadigit{1}}{\isadigit{0}}\ {\isadigit{1}}{\isadigit{1}}{\isacharsemicolon}{\kern0pt}\ \isaconst{zf{\isacharunderscore}{\kern0pt}syntax{\isachardot}{\kern0pt}zz{\isacharunderscore}{\kern0pt}zwf}\ {\isasymlbrace}\isaconst{roNot}{\isasymrbrace}\ {\isasymlbrace}\isaconst{roOr}{\isasymrbrace}\ {\isasymlbrace}\isaconst{roEq}{\isasymrbrace}\ {\isadigit{1}}{\isadigit{0}}\ {\isadigit{1}}{\isadigit{1}}\ \isavar{a}{\isasymrbrakk}\ {\isasymLongrightarrow}\ \isaconst{gz{\isacharunderscore}{\kern0pt}J}\ \isavar{{\isasymGamma}}\ \isavar{a}}%
}%
\SNIP{Hybrids-Paper-Statements:thm:gz-zf-consistency-transfer-fin-0}{%
\isakeywordONE{thm}\isamarkupfalse%
\ gz{\isacharunderscore}{\kern0pt}zf{\isacharunderscore}{\kern0pt}consistency{\isacharunderscore}{\kern0pt}transfer{\isacharunderscore}{\kern0pt}fin%
\isanewline%
}%
\SNIP{Hybrids-Paper-Statements:thm:gz-zf-consistency-transfer-fin-1}{%
\isa{{\isasymlbrakk}\isaconst{prf{\isacharunderscore}{\kern0pt}derives{\isachardot}{\kern0pt}valid}\ {\isacharparenleft}{\kern0pt}\isaconst{gz{\isacharunderscore}{\kern0pt}zder}\ {\isacharparenleft}{\kern0pt}{\isasymlambda}{\isacharunderscore}{\kern0pt}{\isachardot}{\kern0pt}\ \isaconst{True}{\isacharparenright}{\kern0pt}\ {\isacharparenleft}{\kern0pt}{\isasymlambda}\isabound{c}{\isachardot}{\kern0pt}\ \isabound{c}\ {\isasymnoteq}\ \isaconst{zf{\isacharunderscore}{\kern0pt}syntax{\isachardot}{\kern0pt}zf{\isacharunderscore}{\kern0pt}inf}\ {\isasymlbrace}\isaconst{roNot}{\isasymrbrace}\ {\isasymlbrace}\isaconst{roOr}{\isasymrbrace}\ {\isasymlbrace}\isaconst{roEq}{\isasymrbrace}\ {\isadigit{1}}{\isadigit{0}}\ {\isadigit{1}}{\isadigit{1}}{\isacharparenright}{\kern0pt}\ \isavar{wac}{\isacharparenright}{\kern0pt}\ \isavar{P}{\isacharsemicolon}{\kern0pt}\ \isaconst{zf{\isacharunderscore}{\kern0pt}syntax{\isachardot}{\kern0pt}zz{\isacharunderscore}{\kern0pt}zwf{\isacharunderscore}{\kern0pt}prf}\ {\isasymlbrace}\isaconst{roNot}{\isasymrbrace}\ {\isasymlbrace}\isaconst{roOr}{\isasymrbrace}\ {\isasymlbrace}\isaconst{roEq}{\isasymrbrace}\ {\isadigit{1}}{\isadigit{0}}\ {\isadigit{1}}{\isadigit{1}}\ \isavar{P}{\isacharsemicolon}{\kern0pt}\ \isavar{P}\ {\isasymC}{\isasymlbrakk}{\isacharbraceleft}{\kern0pt}{\isacharbar}{\kern0pt}{\isacharbar}{\kern0pt}{\isacharbraceright}{\kern0pt}\ {\isasymturnstile}\ \isactrlbold {\isasymnot}\isactrlbold v\isactrlsub {\isadigit{0}}\ \isactrlbold {\isacharequal}{\kern0pt}\ \isactrlbold v\isactrlsub {\isadigit{0}}{\isasymrbrakk}{\isasymrbrakk}\ {\isasymLongrightarrow}\ {\isacharbraceleft}{\kern0pt}{\isacharbar}{\kern0pt}{\isacharbar}{\kern0pt}{\isacharbraceright}{\kern0pt}\ {\isasymturnstile}\ \isactrlbold {\isadigit{0}}\ \isactrlbold {\isacharequal}{\kern0pt}\ \isactrlbold {\isadigit{1}}}%
}%
\SNIP{Hybrids-Paper-Statements:thm:gz-zf-embed-fin-0}{%
\isakeywordONE{thm}\isamarkupfalse%
\ gz{\isacharunderscore}{\kern0pt}zf{\isacharunderscore}{\kern0pt}embed{\isacharunderscore}{\kern0pt}fin%
\isanewline%
}%
\SNIP{Hybrids-Paper-Statements:thm:gz-zf-embed-fin-1}{%
\isa{{\isasymlbrakk}\isaconst{prf{\isacharunderscore}{\kern0pt}derives{\isachardot}{\kern0pt}valid}\ {\isacharparenleft}{\kern0pt}\isaconst{gz{\isacharunderscore}{\kern0pt}zder}\ {\isacharparenleft}{\kern0pt}{\isasymlambda}{\isacharunderscore}{\kern0pt}{\isachardot}{\kern0pt}\ \isaconst{True}{\isacharparenright}{\kern0pt}\ {\isacharparenleft}{\kern0pt}{\isasymlambda}\isabound{c}{\isachardot}{\kern0pt}\ \isabound{c}\ {\isasymnoteq}\ \isaconst{zf{\isacharunderscore}{\kern0pt}syntax{\isachardot}{\kern0pt}zf{\isacharunderscore}{\kern0pt}inf}\ {\isasymlbrace}\isaconst{roNot}{\isasymrbrace}\ {\isasymlbrace}\isaconst{roOr}{\isasymrbrace}\ {\isasymlbrace}\isaconst{roEq}{\isasymrbrace}\ {\isadigit{1}}{\isadigit{0}}\ {\isadigit{1}}{\isadigit{1}}{\isacharparenright}{\kern0pt}\ \isavar{wac}{\isacharparenright}{\kern0pt}\ \isavar{P}{\isacharsemicolon}{\kern0pt}\ \isaconst{zf{\isacharunderscore}{\kern0pt}syntax{\isachardot}{\kern0pt}zz{\isacharunderscore}{\kern0pt}zwf{\isacharunderscore}{\kern0pt}prf}\ {\isasymlbrace}\isaconst{roNot}{\isasymrbrace}\ {\isasymlbrace}\isaconst{roOr}{\isasymrbrace}\ {\isasymlbrace}\isaconst{roEq}{\isasymrbrace}\ {\isadigit{1}}{\isadigit{0}}\ {\isadigit{1}}{\isadigit{1}}\ \isavar{P}{\isacharsemicolon}{\kern0pt}\ \isavar{P}\ {\isasymC}{\isasymlbrakk}\isavar{{\isasymGamma}}\ {\isasymturnstile}\ \isavar{c}{\isasymrbrakk}{\isasymrbrakk}\ {\isasymLongrightarrow}\ \isaconst{gz{\isacharunderscore}{\kern0pt}J}\ \isavar{{\isasymGamma}}\ \isavar{c}}%
}%
\SNIP{Hybrids-Paper-Statements:context:gzf-eval+4-0}{%
\isakeywordONE{context}\isamarkupfalse%
\ gzf{\isacharunderscore}{\kern0pt}eval%
}%
\SNIP{Hybrids-Paper-Statements:thm:gz-gz-wmodel-bridge-0}{%
\isakeywordONE{thm}\isamarkupfalse%
\ gz{\isacharunderscore}{\kern0pt}gz{\isacharunderscore}{\kern0pt}wmodel{\isacharunderscore}{\kern0pt}bridge%
\isanewline%
}%
\SNIP{Hybrids-Paper-Statements:thm:gz-gz-wmodel-bridge-1}{%
\isa{\isaconst{gz{\isacharunderscore}{\kern0pt}fpmodel}\ \isafree{mem}\ \isafree{memp}\ \isafree{mpair}\ \isafree{muni}\ \isafree{mpow}\ \isafree{mrep}\ \isafree{msep}\ \isafree{momg}\ \isafree{mch}\ \isaconst{gzh}\ \isaconst{gzv}\ {\isacharequal}{\kern0pt}\ \isaconst{gz{\isacharunderscore}{\kern0pt}wmodel}\ \isafree{mem}\ \isafree{memp}\ \isafree{mpair}\ \isafree{muni}\ \isafree{mpow}\ \isafree{mrep}\ \isafree{msep}\ \isafree{momg}\ \isafree{mch}}%
}%
\SNIP{Hybrids-Paper-Statements:thm:gzcm-inst1-core-0}{%
\isakeywordONE{thm}\isamarkupfalse%
\ gzcm{\isacharunderscore}{\kern0pt}inst{\isadigit{1}}{\isacharunderscore}{\kern0pt}core%
\isanewline%
}%
\SNIP{Hybrids-Paper-Statements:thm:gzcm-inst1-core-1}{%
\isa{\isaconst{zf{\isacharunderscore}{\kern0pt}model{\isacharunderscore}{\kern0pt}core}\ \isafree{mem}\ \isafree{memp}\ \isafree{mpair}\ \isafree{muni}\ \isafree{mpow}\ \isafree{mrep}\ \isafree{msep}\ \isafree{mch}\ {\isasymLongrightarrow}\ \isaconst{gzcm{\isacharunderscore}{\kern0pt}model{\isadigit{1}}{\isacharunderscore}{\kern0pt}core}\ \isafree{mem}\ \isafree{memp}\ \isafree{mpair}\ \isafree{muni}\ \isafree{mpow}\ \isafree{mrep}\ \isafree{msep}\ \isafree{momg}\ \isafree{mch}\ \isaconst{gzh}\ \isaconst{gzv}\ {\isacharparenleft}{\kern0pt}\isaconst{gzcmS}\ \isafree{mem}\ \isaconst{gzv}{\isacharparenright}{\kern0pt}\ {\isacharparenleft}{\kern0pt}\isaconst{gzcmR}\ \isafree{mem}\ \isaconst{gzv}{\isacharparenright}{\kern0pt}\ \isaconst{ev{\isadigit{0}}{\isachardot}{\kern0pt}gzcmMotE}}%
}%
\SNIP{Hybrids-Paper-Statements:thm:gz-lfp-inst-0}{%
\isakeywordONE{thm}\isamarkupfalse%
\ gz{\isacharunderscore}{\kern0pt}lfp{\isacharunderscore}{\kern0pt}inst%
\isanewline%
}%
\SNIP{Hybrids-Paper-Statements:thm:gz-lfp-inst-1}{%
\isa{\isaconst{gz{\isacharunderscore}{\kern0pt}lfp}\ \isafree{mem}\ \isafree{memp}\ \isafree{mpair}\ \isafree{muni}\ \isafree{mpow}\ \isafree{mrep}\ \isafree{msep}\ \isafree{momg}\ \isafree{mch}\ \isaconst{gzh}\ \isaconst{gzv}}%
}%
\SNIP{Hybrids-Paper-Statements:thm:gzf-arith-true-w-0}{%
\isakeywordONE{thm}\isamarkupfalse%
\ gzf{\isacharunderscore}{\kern0pt}arith{\isacharunderscore}{\kern0pt}true{\isacharunderscore}{\kern0pt}w%
\isanewline%
}%
\SNIP{Hybrids-Paper-Statements:thm:gzf-arith-true-w-1}{%
\isa{{\isasymlbrakk}\isaconst{gz{\isacharunderscore}{\kern0pt}wmodel}\ \isafree{mem}\ \isafree{memp}\ \isafree{mpair}\ \isafree{muni}\ \isafree{mpow}\ \isafree{mrep}\ \isafree{msep}\ \isafree{momg}\ \isafree{mch}{\isacharsemicolon}{\kern0pt}\ \isaconst{gzf{\isacharunderscore}{\kern0pt}ent}\ \isavar{gp}\ {\isacharbraceleft}{\kern0pt}{\isacharbar}{\kern0pt}{\isacharbar}{\kern0pt}{\isacharbraceright}{\kern0pt}\ \isavar{c}{\isacharsemicolon}{\kern0pt}\ \isaconst{wft}\ \isavar{c}{\isacharsemicolon}{\kern0pt}\ \isaconst{Syntax{\isacharunderscore}{\kern0pt}Term{\isachardot}{\kern0pt}closed}\ \isavar{c}{\isasymrbrakk}\ {\isasymLongrightarrow}\ \isaconst{omv}\ \isavar{c}\ {\isasymlbrace}\isaconst{True}{\isasymrbrace}}%
}%
\SNIP{Hybrids-Paper-Statements:thm:gzf-sound-fin+1-0}{%
\isakeywordONE{thm}\isamarkupfalse%
\ gzf{\isacharunderscore}{\kern0pt}sound{\isacharunderscore}{\kern0pt}fin%
\isanewline%
}%
\SNIP{Hybrids-Paper-Statements:thm:gzf-sound-fin+1-1}{%
\isa{{\isasymlbrakk}\isaconst{zf{\isacharunderscore}{\kern0pt}model{\isacharunderscore}{\kern0pt}core}\ \isafree{mem}\ \isafree{memp}\ \isafree{mpair}\ \isafree{muni}\ \isafree{mpow}\ \isafree{mrep}\ \isafree{msep}\ \isafree{mch}{\isacharsemicolon}{\kern0pt}\ \isaconst{PInf}\ {\isasymnotin}\ \isavar{gp}{\isasymrbrakk}\ {\isasymLongrightarrow}\ {\isasymnot}\ \isaconst{gzf{\isacharunderscore}{\kern0pt}ent}\ \isavar{gp}\ {\isacharbraceleft}{\kern0pt}{\isacharbar}{\kern0pt}{\isacharbar}{\kern0pt}{\isacharbraceright}{\kern0pt}\ {\isacharparenleft}{\kern0pt}\isactrlbold {\isadigit{0}}\ \isactrlbold {\isacharequal}{\kern0pt}\ \isactrlbold {\isadigit{1}}{\isacharparenright}{\kern0pt}}%
}%
\SNIP{Hybrids-Paper-Statements:thm:gzJW-D+1-0}{%
\isakeywordONE{thm}\isamarkupfalse%
\ gzJW{\isacharunderscore}{\kern0pt}D%
\isanewline%
}%
\SNIP{Hybrids-Paper-Statements:thm:gzJW-D+1-1}{%
\isa{{\isasymlbrakk}\isaconst{gzJW}\ \isavar{{\isasymGamma}}\ \isavar{c}{\isacharsemicolon}{\kern0pt}\ {\isasymforall}\isabound{v}{\isachardot}{\kern0pt}\ \isaconst{wftx}\ \isaconst{gzE}\ {\isacharparenleft}{\kern0pt}\isavar{{\isasymsigma}}\ \isabound{v}{\isacharparenright}{\kern0pt}{\isacharsemicolon}{\kern0pt}\ {\isasymAnd}\isabound{h}{\isachardot}{\kern0pt}\ \isabound{h}\ {\isacharbar}{\kern0pt}{\isasymin}{\isacharbar}{\kern0pt}\ \isavar{{\isasymGamma}}\ {\isasymLongrightarrow}\ \isaconst{gzTr}\ \isavar{{\isasymrho}}\ {\isacharparenleft}{\kern0pt}\isavar{{\isasymsigma}}\ {\isasymdownharpoonleft}\ \isabound{h}{\isacharparenright}{\kern0pt}{\isasymrbrakk}\ {\isasymLongrightarrow}\ \isaconst{gzTr}\ \isavar{{\isasymrho}}\ {\isacharparenleft}{\kern0pt}\isavar{{\isasymsigma}}\ {\isasymdownharpoonleft}\ \isavar{c}{\isacharparenright}{\kern0pt}}%
}%
\SNIP{Hybrids-Paper-Statements:thm:gzJW-consistent+1-0}{%
\isakeywordONE{thm}\isamarkupfalse%
\ gzJW{\isacharunderscore}{\kern0pt}consistent%
\isanewline%
}%
\SNIP{Hybrids-Paper-Statements:thm:gzJW-consistent+1-1}{%
\isa{{\isasymnot}\ \isaconst{gzJW}\ {\isacharbraceleft}{\kern0pt}{\isacharbar}{\kern0pt}{\isacharbar}{\kern0pt}{\isacharbraceright}{\kern0pt}\ {\isacharparenleft}{\kern0pt}\isactrlbold {\isadigit{0}}\ \isactrlbold {\isacharequal}{\kern0pt}\ \isactrlbold {\isadigit{1}}{\isacharparenright}{\kern0pt}}%
}%
\SNIP{Hybrids-Paper-Statements:thm:gzJW-gcalc-sig-nind+1-0}{%
\isakeywordONE{thm}\isamarkupfalse%
\ gzJW{\isacharunderscore}{\kern0pt}gcalc{\isacharunderscore}{\kern0pt}sig{\isacharunderscore}{\kern0pt}nind%
\isanewline%
}%
\SNIP{Hybrids-Paper-Statements:thm:gzJW-gcalc-sig-nind+1-1}{%
\isa{\isaconst{gcalc{\isacharunderscore}{\kern0pt}sig{\isacharunderscore}{\kern0pt}nind}\ {\isacharparenleft}{\kern0pt}\isaconst{wftx}\ \isaconst{gzE}{\isacharparenright}{\kern0pt}\ {\isacharparenleft}{\kern0pt}\isaconst{hstepx}\ \isaconst{gzE}{\isacharparenright}{\kern0pt}\ \isaconst{gzJW}}%
}%
\SNIP{Hybrids-Paper-Statements:thm:gzJW-gs-sati+1-0}{%
\isakeywordONE{thm}\isamarkupfalse%
\ gzJW{\isacharunderscore}{\kern0pt}gs{\isacharunderscore}{\kern0pt}sati%
\isanewline%
}%
\SNIP{Hybrids-Paper-Statements:thm:gzJW-gs-sati+1-1}{%
\isa{\isaconst{gzJW}\ \isavar{{\isasymGamma}}\ {\isacharparenleft}{\kern0pt}\isaconst{gzAll}\ {\isacharparenleft}{\kern0pt}\isactrlbold {\isasymlambda}{\isacharparenleft}{\kern0pt}{\isacharparenleft}{\kern0pt}{\isasymupharpoonleft}\isavar{f}{\isacharparenright}{\kern0pt}\ \isactrlbold {\isasymcdot}\ \isactrlbold v\isactrlsub {\isadigit{0}}\ \isactrlbold B{\isacharparenright}{\kern0pt}{\isacharparenright}{\kern0pt}{\isacharparenright}{\kern0pt}\ {\isasymLongrightarrow}\ \isaconst{gzJW}\ \isavar{{\isasymGamma}}\ {\isacharparenleft}{\kern0pt}\isaconst{gzAll}\ \isavar{f}\ \isactrlbold B{\isacharparenright}{\kern0pt}}%
}%
\SNIP{Hybrids-Paper-Statements:thm:gzJW-gs-sep-memD-w+1-0}{%
\isakeywordONE{thm}\isamarkupfalse%
\ gzJW{\isacharunderscore}{\kern0pt}gs{\isacharunderscore}{\kern0pt}sep{\isacharunderscore}{\kern0pt}memD{\isacharunderscore}{\kern0pt}w%
\isanewline%
}%
\SNIP{Hybrids-Paper-Statements:thm:gzJW-gs-sep-memD-w+1-1}{%
\isa{{\isasymlbrakk}\isaconst{gzw{\isacharunderscore}{\kern0pt}sep}\ \isafree{mem}\ \isafree{memp}\ \isafree{mpair}\ \isafree{muni}\ \isafree{mpow}\ \isafree{mrep}\ \isafree{msep}\ \isafree{momg}\ \isafree{mch}{\isacharsemicolon}{\kern0pt}\ \isaconst{gzJW}\ \isavar{{\isasymGamma}}\ {\isacharparenleft}{\kern0pt}\isaconst{gzS}\ \isavar{a}{\isacharparenright}{\kern0pt}{\isacharsemicolon}{\kern0pt}\ \isaconst{gzJW}\ \isavar{{\isasymGamma}}\ {\isacharparenleft}{\kern0pt}\isaconst{gset{\isacharunderscore}{\kern0pt}ops{\isachardot}{\kern0pt}sBall}\ \isaconst{gzMem}\ \isaconst{gzAll}\ \isavar{a}\ {\isacharparenleft}{\kern0pt}\isactrlbold {\isasymlambda}{\isacharparenleft}{\kern0pt}{\isacharparenleft}{\kern0pt}{\isasymupharpoonleft}\isavar{f}{\isacharparenright}{\kern0pt}\ \isactrlbold {\isasymcdot}\ \isactrlbold v\isactrlsub {\isadigit{0}}\ \isactrlbold B{\isacharparenright}{\kern0pt}{\isacharparenright}{\kern0pt}{\isacharparenright}{\kern0pt}{\isacharsemicolon}{\kern0pt}\ \isaconst{gzJW}\ \isavar{{\isasymGamma}}\ {\isacharparenleft}{\kern0pt}\isaconst{gzMem}\ \isavar{x}\ {\isacharparenleft}{\kern0pt}\isaconst{gzSep}\ \isavar{a}\ \isavar{f}{\isacharparenright}{\kern0pt}{\isacharparenright}{\kern0pt}{\isasymrbrakk}\ {\isasymLongrightarrow}\ \isaconst{gzJW}\ \isavar{{\isasymGamma}}\ {\isacharparenleft}{\kern0pt}\isaconst{gzMem}\ \isavar{x}\ \isavar{a}\ \isactrlbold {\isasymand}\ \isavar{f}\ \isactrlbold {\isasymcdot}\ \isavar{x}{\isacharparenright}{\kern0pt}}%
}%
\SNIP{Hybrids-Paper-Statements:thm:gzJW-gzfW-w+1-0}{%
\isakeywordONE{thm}\isamarkupfalse%
\ gzJW{\isacharunderscore}{\kern0pt}gzfW{\isacharunderscore}{\kern0pt}w%
\isanewline%
}%
\SNIP{Hybrids-Paper-Statements:thm:gzJW-gzfW-w+1-1}{%
\isa{\isaconst{gz{\isacharunderscore}{\kern0pt}wmodel}\ \isafree{mem}\ \isafree{memp}\ \isafree{mpair}\ \isafree{muni}\ \isafree{mpow}\ \isafree{mrep}\ \isafree{msep}\ \isafree{momg}\ \isafree{mch}\ {\isasymLongrightarrow}\ \isaconst{gzfW}\ \isaconst{gzS}\ \isaconst{gzEq}\ \isaconst{gzMem}\ \isaconst{gzAll}\ {\isacharparenleft}{\kern0pt}\isaconst{wftx}\ \isaconst{gzE}{\isacharparenright}{\kern0pt}\ {\isacharparenleft}{\kern0pt}\isaconst{hstepx}\ \isaconst{gzE}{\isacharparenright}{\kern0pt}\ \isaconst{gzJW}\ \isaconst{gzEmp}\ \isaconst{gzPair}\ \isaconst{gzUni}\ \isaconst{gzPow}\ \isaconst{gzSep}\ \isaconst{gzRep}\ \isaconst{gzCh}\ \isaconst{gzOmg}}%
}%
\SNIP{Hybrids-Paper-Statements:thm:gzJW-recs+1-0}{%
\isakeywordONE{thm}\isamarkupfalse%
\ gzJW{\isacharunderscore}{\kern0pt}recs%
\isanewline%
}%
\SNIP{Hybrids-Paper-Statements:thm:gzJW-recs+1-1}{%
\isa{\isaconst{gsetW{\isacharunderscore}{\kern0pt}recs}\ \isaconst{gzS}\ \isaconst{gzEq}\ \isaconst{gzMem}\ \isaconst{gzAll}\ {\isacharparenleft}{\kern0pt}\isaconst{wftx}\ \isaconst{gzE}{\isacharparenright}{\kern0pt}\ {\isacharparenleft}{\kern0pt}\isaconst{hstepx}\ \isaconst{gzE}{\isacharparenright}{\kern0pt}\ \isaconst{gzJW}}%
}%
\SNIP{Hybrids-Paper-Statements:thm:gz-All-F+1-0}{%
\isakeywordONE{thm}\isamarkupfalse%
\ gz{\isacharunderscore}{\kern0pt}All{\isacharunderscore}{\kern0pt}F%
\isanewline%
}%
\SNIP{Hybrids-Paper-Statements:thm:gz-All-F+1-1}{%
\isa{\isaconst{gzFa}\ \isavar{{\isasymrho}}\ {\isacharparenleft}{\kern0pt}\isaconst{gzAll}\ \isavar{f}{\isacharparenright}{\kern0pt}\ {\isacharequal}{\kern0pt}\ {\isacharparenleft}{\kern0pt}{\isasymexists}\isabound{x}{\isachardot}{\kern0pt}\ \isaconst{gzFa}\ {\isacharparenleft}{\kern0pt}\isaconst{case{\isacharunderscore}{\kern0pt}nat}\ {\isacharparenleft}{\kern0pt}\isaconst{VS}\ \isabound{x}{\isacharparenright}{\kern0pt}\ \isavar{{\isasymrho}}{\isacharparenright}{\kern0pt}\ {\isacharparenleft}{\kern0pt}{\isacharparenleft}{\kern0pt}{\isasymupharpoonleft}\isavar{f}{\isacharparenright}{\kern0pt}\ \isactrlbold {\isasymcdot}\ \isactrlbold v\isactrlsub {\isadigit{0}}{\isacharparenright}{\kern0pt}{\isacharparenright}{\kern0pt}}%
}%
\SNIP{Hybrids-Paper-Statements:thm:gz-All-T+1-0}{%
\isakeywordONE{thm}\isamarkupfalse%
\ gz{\isacharunderscore}{\kern0pt}All{\isacharunderscore}{\kern0pt}T%
\isanewline%
}%
\SNIP{Hybrids-Paper-Statements:thm:gz-All-T+1-1}{%
\isa{\isaconst{gzTr}\ \isavar{{\isasymrho}}\ {\isacharparenleft}{\kern0pt}\isaconst{gzAll}\ \isavar{f}{\isacharparenright}{\kern0pt}\ {\isacharequal}{\kern0pt}\ {\isacharparenleft}{\kern0pt}{\isasymforall}\isabound{x}{\isachardot}{\kern0pt}\ \isaconst{gzTr}\ {\isacharparenleft}{\kern0pt}\isaconst{case{\isacharunderscore}{\kern0pt}nat}\ {\isacharparenleft}{\kern0pt}\isaconst{VS}\ \isabound{x}{\isacharparenright}{\kern0pt}\ \isavar{{\isasymrho}}{\isacharparenright}{\kern0pt}\ {\isacharparenleft}{\kern0pt}{\isacharparenleft}{\kern0pt}{\isasymupharpoonleft}\isavar{f}{\isacharparenright}{\kern0pt}\ \isactrlbold {\isasymcdot}\ \isactrlbold v\isactrlsub {\isadigit{0}}{\isacharparenright}{\kern0pt}{\isacharparenright}{\kern0pt}}%
}%
\SNIP{Hybrids-Paper-Statements:thm:gz-Mem-TI+1-0}{%
\isakeywordONE{thm}\isamarkupfalse%
\ gz{\isacharunderscore}{\kern0pt}Mem{\isacharunderscore}{\kern0pt}TI%
\isanewline%
}%
\SNIP{Hybrids-Paper-Statements:thm:gz-Mem-TI+1-1}{%
\isa{{\isasymlbrakk}\isaconst{gzv}\ \isavar{{\isasymrho}}\ \isavar{a}\ {\isacharparenleft}{\kern0pt}\isaconst{VS}\ \isavar{x}{\isacharparenright}{\kern0pt}{\isacharsemicolon}{\kern0pt}\ \isaconst{gzv}\ \isavar{{\isasymrho}}\ \isavar{b}\ {\isacharparenleft}{\kern0pt}\isaconst{VS}\ \isavar{y}{\isacharparenright}{\kern0pt}{\isacharsemicolon}{\kern0pt}\ \isafree{mem}\ \isavar{x}\ \isavar{y}{\isasymrbrakk}\ {\isasymLongrightarrow}\ \isaconst{gzTr}\ \isavar{{\isasymrho}}\ {\isacharparenleft}{\kern0pt}\isaconst{gzMem}\ \isavar{a}\ \isavar{b}{\isacharparenright}{\kern0pt}}%
}%
\SNIP{Hybrids-Paper-Statements:thm:gz-SL+1-0}{%
\isakeywordONE{thm}\isamarkupfalse%
\ gz{\isacharunderscore}{\kern0pt}SL%
\isanewline%
}%
\SNIP{Hybrids-Paper-Statements:thm:gz-SL+1-1}{%
\isa{\isaconst{okV}\ \isavar{{\isasymsigma}}\ \isavar{{\isasymrho}{\isadigit{0}}{\isachardot}{\kern0pt}{\isadigit{0}}}\ \isavar{{\isasymrho}}\ {\isasymLongrightarrow}\ \isaconst{gzv}\ \isavar{{\isasymrho}{\isadigit{0}}{\isachardot}{\kern0pt}{\isadigit{0}}}\ {\isacharparenleft}{\kern0pt}\isavar{{\isasymsigma}}\ {\isasymdownharpoonleft}\ \isavar{t}{\isacharparenright}{\kern0pt}\ \isavar{r}\ {\isacharequal}{\kern0pt}\ \isaconst{gzv}\ \isavar{{\isasymrho}}\ \isavar{t}\ \isavar{r}}%
}%
\SNIP{Hybrids-Paper-Statements:thm:gz-app-vinst+1-0}{%
\isakeywordONE{thm}\isamarkupfalse%
\ gz{\isacharunderscore}{\kern0pt}app{\isacharunderscore}{\kern0pt}vinst%
\isanewline%
}%
\SNIP{Hybrids-Paper-Statements:thm:gz-app-vinst+1-1}{%
\isa{\isaconst{gzv}\ \isavar{{\isasymrho}}\ \isavar{a}\ \isavar{c}\ {\isasymLongrightarrow}\ \isaconst{gzv}\ \isavar{{\isasymrho}}\ {\isacharparenleft}{\kern0pt}\isavar{f}\ \isactrlbold {\isasymcdot}\ \isavar{a}{\isacharparenright}{\kern0pt}\ \isavar{r}\ {\isacharequal}{\kern0pt}\ \isaconst{gzv}\ {\isacharparenleft}{\kern0pt}\isaconst{case{\isacharunderscore}{\kern0pt}nat}\ \isavar{c}\ \isavar{{\isasymrho}}{\isacharparenright}{\kern0pt}\ {\isacharparenleft}{\kern0pt}{\isacharparenleft}{\kern0pt}{\isasymupharpoonleft}\isavar{f}{\isacharparenright}{\kern0pt}\ \isactrlbold {\isasymcdot}\ \isactrlbold v\isactrlsub {\isadigit{0}}{\isacharparenright}{\kern0pt}\ \isavar{r}}%
}%
\SNIP{Hybrids-Paper-Statements:thm:gz-dec-pred+1-0}{%
\isakeywordONE{thm}\isamarkupfalse%
\ gz{\isacharunderscore}{\kern0pt}dec{\isacharunderscore}{\kern0pt}pred%
\isanewline%
}%
\SNIP{Hybrids-Paper-Statements:thm:gz-dec-pred+1-1}{%
\isa{{\isasymexists}\isabound{b}{\isachardot}{\kern0pt}\ \isaconst{gzv}\ \isavar{{\isasymrho}{\isacharprime}{\kern0pt}}\ \isavar{t}\ {\isacharparenleft}{\kern0pt}\isaconst{VN}\ {\isasymlbrace}\isabound{b}{\isasymrbrace}{\isacharparenright}{\kern0pt}\ {\isasymLongrightarrow}\ \isaconst{gzv}\ \isavar{{\isasymrho}{\isacharprime}{\kern0pt}}\ \isavar{t}\ {\isacharparenleft}{\kern0pt}\isaconst{VN}\ {\isasymlbrace}\isaconst{gzTr}\ \isavar{{\isasymrho}{\isacharprime}{\kern0pt}}\ \isavar{t}{\isasymrbrace}{\isacharparenright}{\kern0pt}}%
}%
\SNIP{Hybrids-Paper-Statements:thm:gz-det-excl-0}{%
\isakeywordONE{thm}\isamarkupfalse%
\ gz{\isacharunderscore}{\kern0pt}det{\isacharunderscore}{\kern0pt}excl%
\isanewline%
}%
\SNIP{Hybrids-Paper-Statements:thm:gz-det-excl-1}{%
\isa{\isaconst{gzh}\ \isavar{{\isasymrho}}\ \isavar{t}\ \isavar{w}\ {\isasymLongrightarrow}\ {\isacharparenleft}{\kern0pt}{\isasymforall}\isabound{w{\isacharprime}{\kern0pt}}{\isachardot}{\kern0pt}\ \isaconst{gzh}\ \isavar{{\isasymrho}}\ \isavar{t}\ \isabound{w{\isacharprime}{\kern0pt}}\ {\isasymlongrightarrow}\ \isabound{w{\isacharprime}{\kern0pt}}\ {\isacharequal}{\kern0pt}\ \isavar{w}{\isacharparenright}{\kern0pt}\ {\isasymand}\ {\isacharparenleft}{\kern0pt}{\isasymforall}\isabound{r}{\isachardot}{\kern0pt}\ {\isasymnot}\ \isaconst{gzv}\ \isavar{{\isasymrho}}\ \isavar{t}\ \isabound{r}{\isacharparenright}{\kern0pt}\isasep\isanewline%
}%
\SNIP{Hybrids-Paper-Statements:thm:gz-det-excl-2}{%
\isaconst{gzv}\ \isavar{{\isasymrho}}\ \isavar{t}\ \isavar{r}\ {\isasymLongrightarrow}\ {\isacharparenleft}{\kern0pt}{\isasymforall}\isabound{r{\isacharprime}{\kern0pt}}{\isachardot}{\kern0pt}\ \isaconst{gzv}\ \isavar{{\isasymrho}}\ \isavar{t}\ \isabound{r{\isacharprime}{\kern0pt}}\ {\isasymlongrightarrow}\ \isabound{r{\isacharprime}{\kern0pt}}\ {\isacharequal}{\kern0pt}\ \isavar{r}{\isacharparenright}{\kern0pt}\ {\isasymand}\ {\isacharparenleft}{\kern0pt}{\isasymforall}\isabound{w}{\isachardot}{\kern0pt}\ {\isasymnot}\ \isaconst{gzh}\ \isavar{{\isasymrho}}\ \isavar{t}\ \isabound{w}{\isacharparenright}{\kern0pt}}%
}%
\SNIP{Hybrids-Paper-Statements:thm:gz-sep-val+1-0}{%
\isakeywordONE{thm}\isamarkupfalse%
\ gz{\isacharunderscore}{\kern0pt}sep{\isacharunderscore}{\kern0pt}val%
\isanewline%
}%
\SNIP{Hybrids-Paper-Statements:thm:gz-sep-val+1-1}{%
\isa{{\isasymlbrakk}\isaconst{gzv}\ \isavar{{\isasymrho}}\ \isavar{a}\ {\isacharparenleft}{\kern0pt}\isaconst{VS}\ \isavar{A}{\isacharparenright}{\kern0pt}{\isacharsemicolon}{\kern0pt}\ \isaconst{gzTr}\ \isavar{{\isasymrho}}\ {\isacharparenleft}{\kern0pt}\isaconst{gset{\isacharunderscore}{\kern0pt}ops{\isachardot}{\kern0pt}sBall}\ \isaconst{gzMem}\ \isaconst{gzAll}\ \isavar{a}\ {\isacharparenleft}{\kern0pt}\isactrlbold {\isasymlambda}{\isacharparenleft}{\kern0pt}{\isacharparenleft}{\kern0pt}{\isasymupharpoonleft}\isavar{f}{\isacharparenright}{\kern0pt}\ \isactrlbold {\isasymcdot}\ \isactrlbold v\isactrlsub {\isadigit{0}}\ \isactrlbold B{\isacharparenright}{\kern0pt}{\isacharparenright}{\kern0pt}{\isacharparenright}{\kern0pt}{\isasymrbrakk}\ {\isasymLongrightarrow}\ \isaconst{gzv}\ \isavar{{\isasymrho}}\ {\isacharparenleft}{\kern0pt}\isaconst{gzSep}\ \isavar{a}\ \isavar{f}{\isacharparenright}{\kern0pt}\ {\isacharparenleft}{\kern0pt}\isaconst{VS}\ {\isacharparenleft}{\kern0pt}\isafree{msep}\ \isavar{A}\ {\isacharparenleft}{\kern0pt}\isaconst{gzSepP}\ \isavar{{\isasymrho}}\ \isavar{A}\ \isavar{f}{\isacharparenright}{\kern0pt}{\isacharparenright}{\kern0pt}{\isacharparenright}{\kern0pt}}%
}%
\SNIP{Hybrids-Paper-Statements:thm:gz-sig-model+1-0}{%
\isakeywordONE{thm}\isamarkupfalse%
\ gz{\isacharunderscore}{\kern0pt}sig{\isacharunderscore}{\kern0pt}model%
\isanewline%
}%
\SNIP{Hybrids-Paper-Statements:thm:gz-sig-model+1-1}{%
\isa{\isaconst{sig{\isacharunderscore}{\kern0pt}model}\ {\isacharparenleft}{\kern0pt}\isaconst{wftx}\ \isaconst{gzE}{\isacharparenright}{\kern0pt}\ {\isacharparenleft}{\kern0pt}\isaconst{hstepx}\ \isaconst{gzE}{\isacharparenright}{\kern0pt}\ \isaconst{local{\isachardot}{\kern0pt}gzM}}%
}%
\SNIP{Hybrids-Paper-Statements:thm:gz-wmodel-core-of+1-0}{%
\isakeywordONE{thm}\isamarkupfalse%
\ gz{\isacharunderscore}{\kern0pt}wmodel{\isacharunderscore}{\kern0pt}core{\isacharunderscore}{\kern0pt}of%
\isanewline%
}%
\SNIP{Hybrids-Paper-Statements:thm:gz-wmodel-core-of+1-1}{%
\isa{\isaconst{zf{\isacharunderscore}{\kern0pt}model{\isacharunderscore}{\kern0pt}core}\ \isafree{mem}\ \isafree{memp}\ \isafree{mpair}\ \isafree{muni}\ \isafree{mpow}\ \isafree{mrep}\ \isafree{msep}\ \isafree{mch}\ {\isasymLongrightarrow}\ \isaconst{gz{\isacharunderscore}{\kern0pt}wmodel{\isacharunderscore}{\kern0pt}core}\ \isafree{mem}\ \isafree{memp}\ \isafree{mpair}\ \isafree{muni}\ \isafree{mpow}\ \isafree{mrep}\ \isafree{msep}\ \isafree{momg}\ \isafree{mch}}%
}%
\SNIP{Hybrids-Paper-Statements:thm:gz-wmodel-parts+1-0}{%
\isakeywordONE{thm}\isamarkupfalse%
\ gz{\isacharunderscore}{\kern0pt}wmodel{\isacharunderscore}{\kern0pt}parts%
\isanewline%
}%
\SNIP{Hybrids-Paper-Statements:thm:gz-wmodel-parts+1-1}{%
\isa{\isaconst{gz{\isacharunderscore}{\kern0pt}wmodel}\ \isafree{mem}\ \isafree{memp}\ \isafree{mpair}\ \isafree{muni}\ \isafree{mpow}\ \isafree{mrep}\ \isafree{msep}\ \isafree{momg}\ \isafree{mch}\ {\isasymLongrightarrow}\ \isaconst{gz{\isacharunderscore}{\kern0pt}wmodel{\isacharunderscore}{\kern0pt}core}\ \isafree{mem}\ \isafree{memp}\ \isafree{mpair}\ \isafree{muni}\ \isafree{mpow}\ \isafree{mrep}\ \isafree{msep}\ \isafree{momg}\ \isafree{mch}\isasep\isanewline%
}%
\SNIP{Hybrids-Paper-Statements:thm:gz-wmodel-parts+1-2}{%
\isaconst{gz{\isacharunderscore}{\kern0pt}wmodel}\ \isafree{mem}\ \isafree{memp}\ \isafree{mpair}\ \isafree{muni}\ \isafree{mpow}\ \isafree{mrep}\ \isafree{msep}\ \isafree{momg}\ \isafree{mch}\ {\isasymLongrightarrow}\ \isaconst{zm{\isacharunderscore}{\kern0pt}inf}\ \isafree{mem}\ \isafree{memp}\ \isafree{mpair}\ \isafree{muni}\ \isafree{momg}}%
}%
\SNIP{Hybrids-Paper-Statements:thm:gzf-ent-gzJW-fin+1-0}{%
\isakeywordONE{thm}\isamarkupfalse%
\ gzf{\isacharunderscore}{\kern0pt}ent{\isacharunderscore}{\kern0pt}gzJW{\isacharunderscore}{\kern0pt}fin%
\isanewline%
}%
\SNIP{Hybrids-Paper-Statements:thm:gzf-ent-gzJW-fin+1-1}{%
\isa{{\isasymlbrakk}\isaconst{zf{\isacharunderscore}{\kern0pt}model{\isacharunderscore}{\kern0pt}core}\ \isafree{mem}\ \isafree{memp}\ \isafree{mpair}\ \isafree{muni}\ \isafree{mpow}\ \isafree{mrep}\ \isafree{msep}\ \isafree{mch}{\isacharsemicolon}{\kern0pt}\ \isaconst{PInf}\ {\isasymnotin}\ \isavar{gp}{\isacharsemicolon}{\kern0pt}\ \isaconst{gzf{\isacharunderscore}{\kern0pt}ent}\ \isavar{gp}\ \isavar{{\isasymGamma}}\ \isavar{c}{\isasymrbrakk}\ {\isasymLongrightarrow}\ \isaconst{gzJW}\ \isavar{{\isasymGamma}}\ \isavar{c}}%
}%
\SNIP{Hybrids-Paper-Statements:thm:gzf-ent-gzJW-fin-w+1-0}{%
\isakeywordONE{thm}\isamarkupfalse%
\ gzf{\isacharunderscore}{\kern0pt}ent{\isacharunderscore}{\kern0pt}gzJW{\isacharunderscore}{\kern0pt}fin{\isacharunderscore}{\kern0pt}w%
\isanewline%
}%
\SNIP{Hybrids-Paper-Statements:thm:gzf-ent-gzJW-fin-w+1-1}{%
\isa{{\isasymlbrakk}\isaconst{gz{\isacharunderscore}{\kern0pt}wmodel{\isacharunderscore}{\kern0pt}core}\ \isafree{mem}\ \isafree{memp}\ \isafree{mpair}\ \isafree{muni}\ \isafree{mpow}\ \isafree{mrep}\ \isafree{msep}\ \isafree{momg}\ \isafree{mch}{\isacharsemicolon}{\kern0pt}\ \isaconst{PInf}\ {\isasymnotin}\ \isavar{gp}{\isacharsemicolon}{\kern0pt}\ \isaconst{gzf{\isacharunderscore}{\kern0pt}ent}\ \isavar{gp}\ \isavar{{\isasymGamma}}\ \isavar{c}{\isasymrbrakk}\ {\isasymLongrightarrow}\ \isaconst{gzJW}\ \isavar{{\isasymGamma}}\ \isavar{c}}%
}%
\SNIP{Hybrids-Paper-Statements:thm:gzf-ent-gzJW-w+1-0}{%
\isakeywordONE{thm}\isamarkupfalse%
\ gzf{\isacharunderscore}{\kern0pt}ent{\isacharunderscore}{\kern0pt}gzJW{\isacharunderscore}{\kern0pt}w%
\isanewline%
}%
\SNIP{Hybrids-Paper-Statements:thm:gzf-ent-gzJW-w+1-1}{%
\isa{{\isasymlbrakk}\isaconst{gz{\isacharunderscore}{\kern0pt}wmodel}\ \isafree{mem}\ \isafree{memp}\ \isafree{mpair}\ \isafree{muni}\ \isafree{mpow}\ \isafree{mrep}\ \isafree{msep}\ \isafree{momg}\ \isafree{mch}{\isacharsemicolon}{\kern0pt}\ \isaconst{gzf{\isacharunderscore}{\kern0pt}ent}\ \isavar{gp}\ \isavar{{\isasymGamma}}\ \isavar{c}{\isasymrbrakk}\ {\isasymLongrightarrow}\ \isaconst{gzJW}\ \isavar{{\isasymGamma}}\ \isavar{c}}%
}%
\SNIP{Hybrids-Paper-Statements:thm:gzf-sound-w+1-0}{%
\isakeywordONE{thm}\isamarkupfalse%
\ gzf{\isacharunderscore}{\kern0pt}sound{\isacharunderscore}{\kern0pt}w%
\isanewline%
}%
\SNIP{Hybrids-Paper-Statements:thm:gzf-sound-w+1-1}{%
\isa{\isaconst{gz{\isacharunderscore}{\kern0pt}wmodel}\ \isafree{mem}\ \isafree{memp}\ \isafree{mpair}\ \isafree{muni}\ \isafree{mpow}\ \isafree{mrep}\ \isafree{msep}\ \isafree{momg}\ \isafree{mch}\ {\isasymLongrightarrow}\ {\isasymnot}\ \isaconst{gzf{\isacharunderscore}{\kern0pt}ent}\ \isavar{gp}\ {\isacharbraceleft}{\kern0pt}{\isacharbar}{\kern0pt}{\isacharbar}{\kern0pt}{\isacharbraceright}{\kern0pt}\ {\isacharparenleft}{\kern0pt}\isactrlbold {\isadigit{0}}\ \isactrlbold {\isacharequal}{\kern0pt}\ \isactrlbold {\isadigit{1}}{\isacharparenright}{\kern0pt}}%
}%
\SNIP{Hybrids-Paper-Statements:thm:gzv-unique-0}{%
\isakeywordONE{thm}\isamarkupfalse%
\ gzv{\isacharunderscore}{\kern0pt}unique%
\isanewline%
}%
\SNIP{Hybrids-Paper-Statements:thm:gzv-unique-1}{%
\isa{{\isasymlbrakk}\isaconst{gzv}\ \isavar{{\isasymrho}}\ \isavar{t}\ \isavar{r}{\isacharsemicolon}{\kern0pt}\ \isaconst{gzv}\ \isavar{{\isasymrho}}\ \isavar{t}\ \isavar{r{\isacharprime}{\kern0pt}}{\isasymrbrakk}\ {\isasymLongrightarrow}\ \isavar{r{\isacharprime}{\kern0pt}}\ {\isacharequal}{\kern0pt}\ \isavar{r}}%
}%
\SNIP{Hybrids-Paper-Statements:thm:gzw-ch-of+1-0}{%
\isakeywordONE{thm}\isamarkupfalse%
\ gzw{\isacharunderscore}{\kern0pt}ch{\isacharunderscore}{\kern0pt}of%
\isanewline%
}%
\SNIP{Hybrids-Paper-Statements:thm:gzw-ch-of+1-1}{%
\isa{\isaconst{zm{\isacharunderscore}{\kern0pt}choice}\ \isafree{mch}\ {\isasymLongrightarrow}\ \isaconst{gzw{\isacharunderscore}{\kern0pt}ch}\ \isafree{mem}\ \isafree{memp}\ \isafree{mpair}\ \isafree{muni}\ \isafree{mpow}\ \isafree{mrep}\ \isafree{msep}\ \isafree{momg}\ \isafree{mch}}%
}%
\SNIP{Hybrids-Paper-Statements:thm:gzw-found-dec-of+1-0}{%
\isakeywordONE{thm}\isamarkupfalse%
\ gzw{\isacharunderscore}{\kern0pt}found{\isacharunderscore}{\kern0pt}dec{\isacharunderscore}{\kern0pt}of%
\isanewline%
}%
\SNIP{Hybrids-Paper-Statements:thm:gzw-found-dec-of+1-1}{%
\isa{\isaconst{zm{\isacharunderscore}{\kern0pt}base}\ \isafree{mem}\ {\isasymLongrightarrow}\ \isaconst{gzw{\isacharunderscore}{\kern0pt}found{\isacharunderscore}{\kern0pt}dec}\ \isafree{mem}\ \isafree{memp}\ \isafree{mpair}\ \isafree{muni}\ \isafree{mpow}\ \isafree{mrep}\ \isafree{msep}\ \isafree{momg}\ \isafree{mch}}%
}%
\SNIP{Hybrids-Paper-Statements:thm:gzw-found-of+1-0}{%
\isakeywordONE{thm}\isamarkupfalse%
\ gzw{\isacharunderscore}{\kern0pt}found{\isacharunderscore}{\kern0pt}of%
\isanewline%
}%
\SNIP{Hybrids-Paper-Statements:thm:gzw-found-of+1-1}{%
\isa{\isaconst{zm{\isacharunderscore}{\kern0pt}base}\ \isafree{mem}\ {\isasymLongrightarrow}\ \isaconst{gzw{\isacharunderscore}{\kern0pt}found}\ \isafree{mem}\ \isafree{memp}\ \isafree{mpair}\ \isafree{muni}\ \isafree{mpow}\ \isafree{mrep}\ \isafree{msep}\ \isafree{momg}\ \isafree{mch}}%
}%
\SNIP{Hybrids-Paper-Statements:thm:gzw-rep-of+1-0}{%
\isakeywordONE{thm}\isamarkupfalse%
\ gzw{\isacharunderscore}{\kern0pt}rep{\isacharunderscore}{\kern0pt}of%
\isanewline%
}%
\SNIP{Hybrids-Paper-Statements:thm:gzw-rep-of+1-1}{%
\isa{\isaconst{zm{\isacharunderscore}{\kern0pt}rep}\ \isafree{mem}\ \isafree{mrep}\ {\isasymLongrightarrow}\ \isaconst{gzw{\isacharunderscore}{\kern0pt}rep}\ \isafree{mem}\ \isafree{memp}\ \isafree{mpair}\ \isafree{muni}\ \isafree{mpow}\ \isafree{mrep}\ \isafree{msep}\ \isafree{momg}\ \isafree{mch}}%
}%
\SNIP{Hybrids-Paper-Statements:thm:gzw-sep-of+1-0}{%
\isakeywordONE{thm}\isamarkupfalse%
\ gzw{\isacharunderscore}{\kern0pt}sep{\isacharunderscore}{\kern0pt}of%
\isanewline%
}%
\SNIP{Hybrids-Paper-Statements:thm:gzw-sep-of+1-1}{%
\isa{\isaconst{zm{\isacharunderscore}{\kern0pt}sep}\ \isafree{mem}\ \isafree{msep}\ {\isasymLongrightarrow}\ \isaconst{gzw{\isacharunderscore}{\kern0pt}sep}\ \isafree{mem}\ \isafree{memp}\ \isafree{mpair}\ \isafree{muni}\ \isafree{mpow}\ \isafree{mrep}\ \isafree{msep}\ \isafree{momg}\ \isafree{mch}}%
}%
\SNIP{Hybrids-Paper-Statements:context:gz-lfp-0}{%
\isakeywordONE{context}\isamarkupfalse%
\ gz{\isacharunderscore}{\kern0pt}lfp%
}%
\SNIP{Hybrids-Paper-Statements:thm:gz-least-h-0}{%
\isakeywordONE{thm}\isamarkupfalse%
\ gz{\isacharunderscore}{\kern0pt}least{\isacharunderscore}{\kern0pt}h%
\isanewline%
}%
\SNIP{Hybrids-Paper-Statements:thm:gz-least-h-1}{%
\isa{{\isasymlbrakk}{\isasymAnd}\isabound{{\isasymrho}}\ \isabound{t}\ \isabound{w}{\isachardot}{\kern0pt}\ \isaconst{gzOpH}\ \isavar{H}\ \isavar{V}\ \isabound{{\isasymrho}}\ \isabound{t}\ \isabound{w}\ {\isasymLongrightarrow}\ \isavar{H}\ \isabound{{\isasymrho}}\ \isabound{t}\ \isabound{w}{\isacharsemicolon}{\kern0pt}\ {\isasymAnd}\isabound{{\isasymrho}}\ \isabound{t}\ \isabound{r}{\isachardot}{\kern0pt}\ \isaconst{gzOpV}\ \isavar{H}\ \isavar{V}\ \isabound{{\isasymrho}}\ \isabound{t}\ \isabound{r}\ {\isasymLongrightarrow}\ \isavar{V}\ \isabound{{\isasymrho}}\ \isabound{t}\ \isabound{r}{\isacharsemicolon}{\kern0pt}\ \isafree{gzh}\ \isavar{{\isasymrho}}\ \isavar{t}\ \isavar{w}{\isasymrbrakk}\ {\isasymLongrightarrow}\ \isavar{H}\ \isavar{{\isasymrho}}\ \isavar{t}\ \isavar{w}}%
}%
\SNIP{Hybrids-Paper-Statements:thm:gz-least-v-0}{%
\isakeywordONE{thm}\isamarkupfalse%
\ gz{\isacharunderscore}{\kern0pt}least{\isacharunderscore}{\kern0pt}v%
\isanewline%
}%
\SNIP{Hybrids-Paper-Statements:thm:gz-least-v-1}{%
\isa{{\isasymlbrakk}{\isasymAnd}\isabound{{\isasymrho}}\ \isabound{t}\ \isabound{w}{\isachardot}{\kern0pt}\ \isaconst{gzOpH}\ \isavar{H}\ \isavar{V}\ \isabound{{\isasymrho}}\ \isabound{t}\ \isabound{w}\ {\isasymLongrightarrow}\ \isavar{H}\ \isabound{{\isasymrho}}\ \isabound{t}\ \isabound{w}{\isacharsemicolon}{\kern0pt}\ {\isasymAnd}\isabound{{\isasymrho}}\ \isabound{t}\ \isabound{r}{\isachardot}{\kern0pt}\ \isaconst{gzOpV}\ \isavar{H}\ \isavar{V}\ \isabound{{\isasymrho}}\ \isabound{t}\ \isabound{r}\ {\isasymLongrightarrow}\ \isavar{V}\ \isabound{{\isasymrho}}\ \isabound{t}\ \isabound{r}{\isacharsemicolon}{\kern0pt}\ \isafree{gzv}\ \isavar{{\isasymrho}}\ \isavar{t}\ \isavar{r}{\isasymrbrakk}\ {\isasymLongrightarrow}\ \isavar{V}\ \isavar{{\isasymrho}}\ \isavar{t}\ \isavar{r}}%
}%
\SNIP{Hybrids-Paper-Statements:context:gsetW-sep-0}{%
\isakeywordONE{context}\isamarkupfalse%
\ gsetW{\isacharunderscore}{\kern0pt}sep%
}%
\SNIP{Hybrids-Paper-Statements:thm:gz-sep-inst-dec-0}{%
\isakeywordONE{thm}\isamarkupfalse%
\ gz{\isacharunderscore}{\kern0pt}sep{\isacharunderscore}{\kern0pt}inst{\isacharunderscore}{\kern0pt}dec%
\isanewline%
}%
\SNIP{Hybrids-Paper-Statements:thm:gz-sep-inst-dec-1}{%
\isa{{\isasymlbrakk}\isaconst{wfcW}\ \isafree{W}\ \isavar{{\isasymDelta}}{\isacharsemicolon}{\kern0pt}\ \isafree{W}\ \isavar{{\isasympsi}}{\isacharsemicolon}{\kern0pt}\ {\isasymAnd}\isabound{i}{\isachardot}{\kern0pt}\ \isabound{i}\ {\isacharless}{\kern0pt}\ \isavar{k}\ {\isasymLongrightarrow}\ \isavar{{\isasymDelta}}\ {\isasymturnstile}\ \isafree{sS}\ {\isacharparenleft}{\kern0pt}\isaconst{trmVar}\ \isabound{i}{\isacharparenright}{\kern0pt}{\isacharsemicolon}{\kern0pt}\ {\isasymAnd}\isabound{{\isasymDelta}{\isacharprime}{\kern0pt}}\ \isabound{x}{\isachardot}{\kern0pt}\ {\isasymlbrakk}\isaconst{wfcW}\ \isafree{W}\ \isabound{{\isasymDelta}{\isacharprime}{\kern0pt}}{\isacharsemicolon}{\kern0pt}\ {\isasymAnd}\isabound{i}{\isachardot}{\kern0pt}\ \isabound{i}\ {\isacharless}{\kern0pt}\ \isavar{k}\ {\isasymLongrightarrow}\ \isabound{{\isasymDelta}{\isacharprime}{\kern0pt}}\ {\isasymturnstile}\ \isafree{sS}\ {\isacharparenleft}{\kern0pt}\isaconst{trmVar}\ \isabound{i}{\isacharparenright}{\kern0pt}{\isacharsemicolon}{\kern0pt}\ \isabound{{\isasymDelta}{\isacharprime}{\kern0pt}}\ {\isasymturnstile}\ \isafree{sS}\ \isabound{x}{\isasymrbrakk}\ {\isasymLongrightarrow}\ \isabound{{\isasymDelta}{\isacharprime}{\kern0pt}}\ {\isasymturnstile}\ \isaconst{gzms}\ {\isacharbrackleft}{\kern0pt}\isabound{x}{\isacharbrackright}{\kern0pt}\ {\isasymdownharpoonleft}\ \isavar{{\isasympsi}}\ \isactrlbold B{\isasymrbrakk}\ {\isasymLongrightarrow}\ \isavar{{\isasymDelta}}\ {\isasymturnstile}\ \isaconst{gz{\isacharunderscore}{\kern0pt}sep{\isacharunderscore}{\kern0pt}tau}\ \isavar{{\isasympsi}}}%
}%
\SNIP{Hybrids-Paper-Statements:thm:gs-sep-S-0}{%
\isakeywordONE{thm}\isamarkupfalse%
\ gs{\isacharunderscore}{\kern0pt}sep{\isacharunderscore}{\kern0pt}S%
\isanewline%
}%
\SNIP{Hybrids-Paper-Statements:thm:gs-sep-S-1}{%
\isa{{\isasymlbrakk}\isavar{{\isasymGamma}}\ {\isasymturnstile}\ \isafree{sS}\ \isavar{a}{\isacharsemicolon}{\kern0pt}\ \isavar{{\isasymGamma}}\ {\isasymturnstile}\ \isaconst{sBall}\ \isavar{a}\ {\isacharparenleft}{\kern0pt}\isactrlbold {\isasymlambda}{\isacharparenleft}{\kern0pt}{\isacharparenleft}{\kern0pt}{\isasymupharpoonleft}\isavar{f}{\isacharparenright}{\kern0pt}\ \isactrlbold {\isasymcdot}\ \isactrlbold v\isactrlsub {\isadigit{0}}\ \isactrlbold B{\isacharparenright}{\kern0pt}{\isacharparenright}{\kern0pt}{\isasymrbrakk}\ {\isasymLongrightarrow}\ \isavar{{\isasymGamma}}\ {\isasymturnstile}\ \isafree{sS}\ {\isacharparenleft}{\kern0pt}\isafree{sSep}\ \isavar{a}\ \isavar{f}{\isacharparenright}{\kern0pt}}%
}%
\SNIP{Hybrids-Paper-Statements:context:gzfW-hf-0}{%
\isakeywordONE{context}\isamarkupfalse%
\ gzfW{\isacharunderscore}{\kern0pt}hf%
}%
\SNIP{Hybrids-Paper-Statements:thm:gz-zf-embed-noinf-0}{%
\isakeywordONE{thm}\isamarkupfalse%
\ gz{\isacharunderscore}{\kern0pt}zf{\isacharunderscore}{\kern0pt}embed{\isacharunderscore}{\kern0pt}noinf%
\isanewline%
}%
\SNIP{Hybrids-Paper-Statements:thm:gz-zf-embed-noinf-1}{%
\isa{{\isasymlbrakk}\isaconst{prf{\isacharunderscore}{\kern0pt}derives{\isachardot}{\kern0pt}valid}\ {\isacharparenleft}{\kern0pt}\isaconst{gz{\isacharunderscore}{\kern0pt}zder}\ {\isacharparenleft}{\kern0pt}{\isasymlambda}{\isacharunderscore}{\kern0pt}{\isachardot}{\kern0pt}\ \isaconst{True}{\isacharparenright}{\kern0pt}\ {\isacharparenleft}{\kern0pt}{\isasymlambda}\isabound{c}{\isachardot}{\kern0pt}\ \isabound{c}\ {\isasymnoteq}\ \isaconst{zf{\isacharunderscore}{\kern0pt}syntax{\isachardot}{\kern0pt}zf{\isacharunderscore}{\kern0pt}inf}\ {\isasymlbrace}\isaconst{roNot}{\isasymrbrace}\ {\isasymlbrace}\isaconst{roOr}{\isasymrbrace}\ {\isasymlbrace}\isaconst{roEq}{\isasymrbrace}\ {\isadigit{1}}{\isadigit{0}}\ {\isadigit{1}}{\isadigit{1}}{\isacharparenright}{\kern0pt}\ \isavar{wac}{\isacharparenright}{\kern0pt}\ \isavar{P}{\isacharsemicolon}{\kern0pt}\ \isaconst{zf{\isacharunderscore}{\kern0pt}syntax{\isachardot}{\kern0pt}zz{\isacharunderscore}{\kern0pt}zwf{\isacharunderscore}{\kern0pt}prf}\ {\isasymlbrace}\isaconst{roNot}{\isasymrbrace}\ {\isasymlbrace}\isaconst{roOr}{\isasymrbrace}\ {\isasymlbrace}\isaconst{roEq}{\isasymrbrace}\ {\isadigit{1}}{\isadigit{0}}\ {\isadigit{1}}{\isadigit{1}}\ \isavar{P}{\isacharsemicolon}{\kern0pt}\ \isavar{P}\ {\isasymC}{\isasymlbrakk}\isavar{{\isasymGamma}}\ {\isasymturnstile}\ \isavar{c}{\isasymrbrakk}{\isasymrbrakk}\ {\isasymLongrightarrow}\ \isaconst{gz{\isacharunderscore}{\kern0pt}J}\ \isavar{{\isasymGamma}}\ \isavar{c}}%
}%
\SNIP{Hybrids-Paper-Statements:context:gzaW-ac-0}{%
\isakeywordONE{context}\isamarkupfalse%
\ gzaW{\isacharunderscore}{\kern0pt}ac%
}%
\SNIP{Hybrids-Paper-Statements:thm:gza-ac-concl-0}{%
\isakeywordONE{thm}\isamarkupfalse%
\ gza{\isacharunderscore}{\kern0pt}ac{\isacharunderscore}{\kern0pt}concl%
\isanewline%
}%
\SNIP{Hybrids-Paper-Statements:thm:gza-ac-concl-1}{%
\isa{{\isasymlbrakk}\isaconst{wfcW}\ \isafree{W}\ \isavar{{\isasymDelta}}{\isacharsemicolon}{\kern0pt}\ \isavar{{\isasymDelta}}\ {\isasymturnstile}\ \isafree{sS}\ \isavar{F}{\isacharsemicolon}{\kern0pt}\ \isavar{{\isasymDelta}}\ {\isasymturnstile}\ \isaconst{gzms}\ {\isacharbrackleft}{\kern0pt}\isavar{F}{\isacharbrackright}{\kern0pt}\ {\isasymdownharpoonleft}\ \isaconst{gzacH{\isadigit{1}}}{\isacharsemicolon}{\kern0pt}\ \isavar{{\isasymDelta}}\ {\isasymturnstile}\ \isaconst{gzms}\ {\isacharbrackleft}{\kern0pt}\isavar{F}{\isacharbrackright}{\kern0pt}\ {\isasymdownharpoonleft}\ \isaconst{gzacH{\isadigit{2}}}{\isasymrbrakk}\ {\isasymLongrightarrow}\ \isavar{{\isasymDelta}}\ {\isasymturnstile}\ \isaconst{gzms}\ {\isacharbrackleft}{\kern0pt}\isavar{F}{\isacharbrackright}{\kern0pt}\ {\isasymdownharpoonleft}\ \isaconst{gzacC}}%
}%
\SNIP{Hybrids-Paper-Statements:thm:gza-rep-gate-0}{%
\isakeywordONE{thm}\isamarkupfalse%
\ gza{\isacharunderscore}{\kern0pt}rep{\isacharunderscore}{\kern0pt}gate%
\isanewline%
}%
\SNIP{Hybrids-Paper-Statements:thm:gza-rep-gate-1}{%
\isa{{\isasymlbrakk}\isaconst{wfcW}\ \isafree{W}\ \isavar{{\isasymDelta}}{\isacharsemicolon}{\kern0pt}\ \isavar{{\isasymDelta}}\ {\isasymturnstile}\ \isafree{sS}\ \isavar{F}{\isacharsemicolon}{\kern0pt}\ \isavar{{\isasymDelta}}\ {\isasymturnstile}\ \isaconst{gzms}\ {\isacharbrackleft}{\kern0pt}\isavar{F}{\isacharbrackright}{\kern0pt}\ {\isasymdownharpoonleft}\ \isaconst{gzacH{\isadigit{1}}}{\isasymrbrakk}\ {\isasymLongrightarrow}\ \isavar{{\isasymDelta}}\ {\isasymturnstile}\ \isaconst{sBall}\ \isavar{F}\ {\isacharparenleft}{\kern0pt}\isactrlbold {\isasymlambda}\isafree{sS}\ {\isacharparenleft}{\kern0pt}{\isacharparenleft}{\kern0pt}{\isasymupharpoonleft}\isaconst{gzacF}{\isacharparenright}{\kern0pt}\ \isactrlbold {\isasymcdot}\ \isactrlbold v\isactrlsub {\isadigit{0}}{\isacharparenright}{\kern0pt}{\isacharparenright}{\kern0pt}}%
}%
\SNIP{Hybrids-Paper-Statements:thm:gza-tv-0}{%
\isakeywordONE{thm}\isamarkupfalse%
\ gza{\isacharunderscore}{\kern0pt}tv%
\isanewline%
}%
\SNIP{Hybrids-Paper-Statements:thm:gza-tv-1}{%
\isa{{\isasymlbrakk}\isaconst{wfcW}\ \isafree{W}\ \isavar{{\isasymDelta}}{\isacharsemicolon}{\kern0pt}\ \isavar{{\isasymDelta}}\ {\isasymturnstile}\ \isafree{sS}\ \isavar{F}{\isacharsemicolon}{\kern0pt}\ \isavar{{\isasymDelta}}\ {\isasymturnstile}\ \isafree{sS}\ \isavar{x}{\isacharsemicolon}{\kern0pt}\ \isavar{{\isasymDelta}}\ {\isasymturnstile}\ \isafree{sMem}\ \isavar{x}\ \isavar{F}{\isacharsemicolon}{\kern0pt}\ \isavar{{\isasymDelta}}\ {\isasymturnstile}\ \isaconst{gzms}\ {\isacharbrackleft}{\kern0pt}\isavar{F}{\isacharbrackright}{\kern0pt}\ {\isasymdownharpoonleft}\ \isaconst{gzacH{\isadigit{1}}}{\isasymrbrakk}\ {\isasymLongrightarrow}\ \isavar{{\isasymDelta}}\ {\isasymturnstile}\ \isafree{sS}\ {\isacharparenleft}{\kern0pt}\isaconst{gzch}\ \isavar{x}{\isacharparenright}{\kern0pt}\isasep\isanewline%
}%
\SNIP{Hybrids-Paper-Statements:thm:gza-tv-2}{%
{\isasymlbrakk}\isaconst{wfcW}\ \isafree{W}\ \isavar{{\isasymDelta}}{\isacharsemicolon}{\kern0pt}\ \isavar{{\isasymDelta}}\ {\isasymturnstile}\ \isafree{sS}\ \isavar{F}{\isacharsemicolon}{\kern0pt}\ \isavar{{\isasymDelta}}\ {\isasymturnstile}\ \isafree{sS}\ \isavar{x}{\isacharsemicolon}{\kern0pt}\ \isavar{{\isasymDelta}}\ {\isasymturnstile}\ \isafree{sMem}\ \isavar{x}\ \isavar{F}{\isacharsemicolon}{\kern0pt}\ \isavar{{\isasymDelta}}\ {\isasymturnstile}\ \isaconst{gzms}\ {\isacharbrackleft}{\kern0pt}\isavar{F}{\isacharbrackright}{\kern0pt}\ {\isasymdownharpoonleft}\ \isaconst{gzacH{\isadigit{1}}}{\isasymrbrakk}\ {\isasymLongrightarrow}\ \isavar{{\isasymDelta}}\ {\isasymturnstile}\ \isafree{sMem}\ {\isacharparenleft}{\kern0pt}\isaconst{gzch}\ \isavar{x}{\isacharparenright}{\kern0pt}\ \isavar{x}\isasep\isanewline%
}%
\SNIP{Hybrids-Paper-Statements:thm:gza-tv-3}{%
{\isasymlbrakk}\isaconst{wfcW}\ \isafree{W}\ \isavar{{\isasymDelta}}{\isacharsemicolon}{\kern0pt}\ \isavar{{\isasymDelta}}\ {\isasymturnstile}\ \isafree{sS}\ \isavar{F}{\isacharsemicolon}{\kern0pt}\ \isavar{{\isasymDelta}}\ {\isasymturnstile}\ \isafree{sS}\ \isavar{x}{\isacharsemicolon}{\kern0pt}\ \isavar{{\isasymDelta}}\ {\isasymturnstile}\ \isafree{sMem}\ \isavar{x}\ \isavar{F}{\isacharsemicolon}{\kern0pt}\ \isavar{{\isasymDelta}}\ {\isasymturnstile}\ \isaconst{gzms}\ {\isacharbrackleft}{\kern0pt}\isavar{F}{\isacharbrackright}{\kern0pt}\ {\isasymdownharpoonleft}\ \isaconst{gzacH{\isadigit{1}}}{\isasymrbrakk}\ {\isasymLongrightarrow}\ \isavar{{\isasymDelta}}\ {\isasymturnstile}\ \isafree{sEq}\ {\isacharparenleft}{\kern0pt}\isaconst{gzacF}\ \isactrlbold {\isasymcdot}\ \isavar{x}{\isacharparenright}{\kern0pt}\ {\isacharparenleft}{\kern0pt}\isaconst{gzch}\ \isavar{x}{\isacharparenright}{\kern0pt}}%
}%
\SNIP{Hybrids-Paper-Statements:thm:gza-uniq-0}{%
\isakeywordONE{thm}\isamarkupfalse%
\ gza{\isacharunderscore}{\kern0pt}uniq%
\isanewline%
}%
\SNIP{Hybrids-Paper-Statements:thm:gza-uniq-1}{%
\isa{{\isasymlbrakk}\isaconst{wfcW}\ \isafree{W}\ \isavar{{\isasymDelta}}{\isacharsemicolon}{\kern0pt}\ \isavar{{\isasymDelta}}\ {\isasymturnstile}\ \isafree{sS}\ \isavar{F}{\isacharsemicolon}{\kern0pt}\ \isavar{{\isasymDelta}}\ {\isasymturnstile}\ \isafree{sS}\ \isavar{x}{\isacharsemicolon}{\kern0pt}\ \isavar{{\isasymDelta}}\ {\isasymturnstile}\ \isafree{sMem}\ \isavar{x}\ \isavar{F}{\isacharsemicolon}{\kern0pt}\ \isavar{{\isasymDelta}}\ {\isasymturnstile}\ \isaconst{gzms}\ {\isacharbrackleft}{\kern0pt}\isavar{F}{\isacharbrackright}{\kern0pt}\ {\isasymdownharpoonleft}\ \isaconst{gzacH{\isadigit{1}}}{\isacharsemicolon}{\kern0pt}\ \isavar{{\isasymDelta}}\ {\isasymturnstile}\ \isaconst{gzms}\ {\isacharbrackleft}{\kern0pt}\isavar{F}{\isacharbrackright}{\kern0pt}\ {\isasymdownharpoonleft}\ \isaconst{gzacH{\isadigit{2}}}{\isacharsemicolon}{\kern0pt}\ \isavar{{\isasymDelta}}\ {\isasymturnstile}\ \isafree{sS}\ \isavar{w{\isacharprime}{\kern0pt}}{\isacharsemicolon}{\kern0pt}\ \isavar{{\isasymDelta}}\ {\isasymturnstile}\ \isafree{sMem}\ \isavar{w{\isacharprime}{\kern0pt}}\ \isavar{x}{\isacharsemicolon}{\kern0pt}\ \isavar{{\isasymDelta}}\ {\isasymturnstile}\ \isafree{sMem}\ \isavar{w{\isacharprime}{\kern0pt}}\ {\isacharparenleft}{\kern0pt}\isafree{sRep}\ \isavar{F}\ \isaconst{gzacF}{\isacharparenright}{\kern0pt}{\isasymrbrakk}\ {\isasymLongrightarrow}\ \isavar{{\isasymDelta}}\ {\isasymturnstile}\ \isafree{sEq}\ \isavar{w{\isacharprime}{\kern0pt}}\ {\isacharparenleft}{\kern0pt}\isaconst{gzch}\ \isavar{x}{\isacharparenright}{\kern0pt}}%
}%
\SNIP{Hybrids-Paper-Statements:context:gzcm-model1+2-0}{%
\isakeywordONE{context}\isamarkupfalse%
\ gzcm{\isacharunderscore}{\kern0pt}model{\isadigit{1}}%
}%
\SNIP{Hybrids-Paper-Statements:thm:gzcm-sound1-0}{%
\isakeywordONE{thm}\isamarkupfalse%
\ gzcm{\isacharunderscore}{\kern0pt}sound{\isadigit{1}}%
\isanewline%
}%
\SNIP{Hybrids-Paper-Statements:thm:gzcm-sound1-1}{%
\isa{{\isasymnot}\ \isaconst{gzf{\isacharunderscore}{\kern0pt}ent}\ \isavar{gp}\ {\isacharbraceleft}{\kern0pt}{\isacharbar}{\kern0pt}{\isacharbar}{\kern0pt}{\isacharbraceright}{\kern0pt}\ {\isacharparenleft}{\kern0pt}\isactrlbold {\isadigit{0}}\ \isactrlbold {\isacharequal}{\kern0pt}\ \isactrlbold {\isadigit{1}}{\isacharparenright}{\kern0pt}}%
}%
\SNIP{Hybrids-Paper-Statements:context:gzcm-model1-core-0}{%
\isakeywordONE{context}\isamarkupfalse%
\ gzcm{\isacharunderscore}{\kern0pt}model{\isadigit{1}}{\isacharunderscore}{\kern0pt}core%
}%
\SNIP{Hybrids-Paper-Statements:thm:gzcm-tier2-core-0}{%
\isakeywordONE{thm}\isamarkupfalse%
\ gzcm{\isacharunderscore}{\kern0pt}tier{\isadigit{2}}{\isacharunderscore}{\kern0pt}core%
\isanewline%
}%
\SNIP{Hybrids-Paper-Statements:thm:gzcm-tier2-core-1}{%
\isa{\isaconst{gzcm{\isacharunderscore}{\kern0pt}model{\isadigit{2}}{\isacharunderscore}{\kern0pt}core}\ \isafree{mem}\ \isafree{memp}\ \isafree{mpair}\ \isafree{muni}\ \isafree{mpow}\ \isafree{mrep}\ \isafree{msep}\ \isafree{momg}\ \isafree{mch}\ \isafree{gzh}\ \isafree{gzv}\ \isafree{ClsS}\ \isafree{ClsR}}%
}%
\SNIP{Hybrids-Paper-Statements:context:gzf-evalO-0}{%
\isakeywordONE{context}\isamarkupfalse%
\ gzf{\isacharunderscore}{\kern0pt}evalO%
}%
\SNIP{Hybrids-Paper-Statements:thm:gzf-arith-true-w+1-0}{%
\isakeywordONE{thm}\isamarkupfalse%
\ gzf{\isacharunderscore}{\kern0pt}arith{\isacharunderscore}{\kern0pt}true{\isacharunderscore}{\kern0pt}w%
\isanewline%
}%
\SNIP{Hybrids-Paper-Statements:thm:gzf-arith-true-w+1-1}{%
\isa{{\isasymlbrakk}\isaconst{gz{\isacharunderscore}{\kern0pt}fpmodel}\ \isafree{mem}\ \isafree{memp}\ \isafree{mpair}\ \isafree{muni}\ \isafree{mpow}\ \isafree{mrep}\ \isafree{msep}\ \isafree{momg}\ \isafree{mch}\ \isafree{gzh}\ \isafree{gzv}{\isacharsemicolon}{\kern0pt}\ \isaconst{gzf{\isacharunderscore}{\kern0pt}ent}\ \isavar{gp}\ {\isacharbraceleft}{\kern0pt}{\isacharbar}{\kern0pt}{\isacharbar}{\kern0pt}{\isacharbraceright}{\kern0pt}\ \isavar{c}{\isacharsemicolon}{\kern0pt}\ \isaconst{wft}\ \isavar{c}{\isacharsemicolon}{\kern0pt}\ \isaconst{Syntax{\isacharunderscore}{\kern0pt}Term{\isachardot}{\kern0pt}closed}\ \isavar{c}{\isasymrbrakk}\ {\isasymLongrightarrow}\ \isaconst{omv}\ \isavar{c}\ {\isasymlbrace}\isaconst{True}{\isasymrbrace}}%
}%
\SNIP{Hybrids-Paper-Statements:context:rim-host-0}{%
\isakeywordONE{context}\isamarkupfalse%
\ rim{\isacharunderscore}{\kern0pt}host%
}%
\SNIP{Hybrids-Paper-Statements:thm:imp-E-0}{%
\isakeywordONE{thm}\isamarkupfalse%
\ imp{\isacharunderscore}{\kern0pt}E%
\isanewline%
}%
\SNIP{Hybrids-Paper-Statements:thm:imp-E-1}{%
\isa{{\isasymlbrakk}\isavar{{\isasymGamma}}\ {\isasymturnstile}\ \isafree{imp}\ \isavar{D}\ \isavar{x}\ \isavar{x{\isacharprime}{\kern0pt}}\ \isavar{w}\ \isavar{es}\ \isavar{b}{\isacharsemicolon}{\kern0pt}\ \isavar{{\isasymGamma}}\ {\isasymturnstile}\ \isaconst{rim{\isacharunderscore}{\kern0pt}hyp}\ \isafree{imp}\ \isavar{D}\ \isaconst{gmsV}\ \isavar{es}\ \isavar{x}\ \isavar{x{\isacharprime}{\kern0pt}}\ \isavar{w}{\isacharsemicolon}{\kern0pt}\ \isafree{W}\ \isavar{b}{\isasymrbrakk}\ {\isasymLongrightarrow}\ \isavar{{\isasymGamma}}\ {\isasymturnstile}\ \isavar{b}}%
}%
\SNIP{Hybrids-Paper-Statements:thm:imp-I-0}{%
\isakeywordONE{thm}\isamarkupfalse%
\ imp{\isacharunderscore}{\kern0pt}I%
\isanewline%
}%
\SNIP{Hybrids-Paper-Statements:thm:imp-I-1}{%
\isa{{\isasymlbrakk}\isafree{adm}\ \isavar{D}{\isacharsemicolon}{\kern0pt}\ \isavar{{\isasymGamma}}\ {\isasymturnstile}\ \isavar{x}\ \isactrlbold N{\isacharsemicolon}{\kern0pt}\ \isavar{{\isasymGamma}}\ {\isasymturnstile}\ \isavar{x{\isacharprime}{\kern0pt}}\ \isactrlbold N{\isacharsemicolon}{\kern0pt}\ \isavar{{\isasymGamma}}\ {\isasymturnstile}\ \isavar{w}\ \isactrlbold N{\isacharsemicolon}{\kern0pt}\ {\isasymforall}\isabound{e}{\isasymin}\isaconst{set}\ \isavar{es}{\isachardot}{\kern0pt}\ \isavar{{\isasymGamma}}\ {\isasymturnstile}\ \isabound{e}\ \isactrlbold N{\isacharsemicolon}{\kern0pt}\ \isaconst{rim{\isacharunderscore}{\kern0pt}hyp}\ \isafree{imp}\ \isavar{D}\ \isaconst{gmsV}\ \isavar{es}\ \isavar{x}\ \isavar{x{\isacharprime}{\kern0pt}}\ \isavar{w}\ {\isasymtriangleright}\ \isavar{{\isasymGamma}}\ {\isasymturnstile}\ \isavar{b}{\isasymrbrakk}\ {\isasymLongrightarrow}\ \isavar{{\isasymGamma}}\ {\isasymturnstile}\ \isafree{imp}\ \isavar{D}\ \isavar{x}\ \isavar{x{\isacharprime}{\kern0pt}}\ \isavar{w}\ \isavar{es}\ \isavar{b}}%
}%
\SNIP{Hybrids-Paper-Statements:thm:rim-C-subRec-0}{%
\isakeywordONE{thm}\isamarkupfalse%
\ rim{\isacharunderscore}{\kern0pt}C{\isacharunderscore}{\kern0pt}subRec%
\isanewline%
}%
\SNIP{Hybrids-Paper-Statements:thm:rim-C-subRec-1}{%
\isa{\isaconst{rga{\isachardot}{\kern0pt}gmkC}\ {\isacharparenleft}{\kern0pt}\isaconst{gms{\isacharunderscore}{\kern0pt}subO}\ \isavar{{\isasymtau}}\ {\isacharparenleft}{\kern0pt}\isaconst{gmsRec}\ \isavar{w}\ \isavar{y}\ \isavar{z}{\isacharparenright}{\kern0pt}{\isacharparenright}{\kern0pt}\ \isavar{{\isasymrho}}\ {\isacharequal}{\kern0pt}\ \isaconst{rga{\isachardot}{\kern0pt}gmkRc}\ {\isacharparenleft}{\kern0pt}\isaconst{rga{\isachardot}{\kern0pt}gmkC}\ {\isacharparenleft}{\kern0pt}\isaconst{gms{\isacharunderscore}{\kern0pt}subO}\ \isavar{{\isasymtau}}\ \isavar{w}{\isacharparenright}{\kern0pt}\ \isavar{{\isasymrho}}{\isacharparenright}{\kern0pt}\ {\isacharparenleft}{\kern0pt}\isaconst{rga{\isachardot}{\kern0pt}gmkC}\ {\isacharparenleft}{\kern0pt}\isaconst{gms{\isacharunderscore}{\kern0pt}subO}\ \isavar{{\isasymtau}}\ \isavar{y}{\isacharparenright}{\kern0pt}\ \isavar{{\isasymrho}}{\isacharparenright}{\kern0pt}\ {\isacharparenleft}{\kern0pt}\isaconst{rga{\isachardot}{\kern0pt}gmkC}\ {\isacharparenleft}{\kern0pt}\isaconst{gms{\isacharunderscore}{\kern0pt}subO}\ \isavar{{\isasymtau}}\ {\isacharparenleft}{\kern0pt}\isaconst{gmsLam}\ {\isacharparenleft}{\kern0pt}\isaconst{gmsLam}\ \isavar{z}{\isacharparenright}{\kern0pt}{\isacharparenright}{\kern0pt}{\isacharparenright}{\kern0pt}\ \isavar{{\isasymrho}}{\isacharparenright}{\kern0pt}}%
}%
\SNIP{Hybrids-Paper-Statements:thm:rim-EG-sub-0}{%
\isakeywordONE{thm}\isamarkupfalse%
\ rim{\isacharunderscore}{\kern0pt}EG{\isacharunderscore}{\kern0pt}sub%
\isanewline%
}%
\SNIP{Hybrids-Paper-Statements:thm:rim-EG-sub-1}{%
\isa{{\isasymlbrakk}\isaconst{rim{\isacharunderscore}{\kern0pt}EG}\ \isavar{{\isasymDelta}{\isacharprime}{\kern0pt}}\ \isavar{a}\ \isavar{A}{\isacharsemicolon}{\kern0pt}\ \isaconst{rim{\isacharunderscore}{\kern0pt}SubR}\ \isavar{{\isasymsigma}}\ \isavar{{\isasymDelta}}\ \isavar{{\isasymDelta}{\isacharprime}{\kern0pt}}{\isasymrbrakk}\ {\isasymLongrightarrow}\ \isaconst{rim{\isacharunderscore}{\kern0pt}EG}\ \isavar{{\isasymDelta}}\ {\isacharparenleft}{\kern0pt}\isaconst{gms{\isacharunderscore}{\kern0pt}subO}\ \isavar{{\isasymsigma}}\ \isavar{a}{\isacharparenright}{\kern0pt}\ {\isacharparenleft}{\kern0pt}\isaconst{gms{\isacharunderscore}{\kern0pt}subT}\ \isavar{{\isasymsigma}}\ \isavar{A}{\isacharparenright}{\kern0pt}}%
}%
\SNIP{Hybrids-Paper-Statements:thm:rim-KT-RelEq-0}{%
\isakeywordONE{thm}\isamarkupfalse%
\ rim{\isacharunderscore}{\kern0pt}KT{\isacharunderscore}{\kern0pt}RelEq%
\isanewline%
}%
\SNIP{Hybrids-Paper-Statements:thm:rim-KT-RelEq-1}{%
\isa{{\isasymlbrakk}\isaconst{rim{\isacharunderscore}{\kern0pt}RelEq}\ \isavar{{\isasymDelta}{\isadigit{1}}{\isachardot}{\kern0pt}{\isadigit{0}}}\ \isavar{{\isasymDelta}{\isadigit{2}}{\isachardot}{\kern0pt}{\isadigit{0}}}{\isacharsemicolon}{\kern0pt}\ \isaconst{rim{\isacharunderscore}{\kern0pt}KT}\ \isavar{{\isasymDelta}{\isadigit{1}}{\isachardot}{\kern0pt}{\isadigit{0}}}\ \isavar{Zt}{\isasymrbrakk}\ {\isasymLongrightarrow}\ \isaconst{rim{\isacharunderscore}{\kern0pt}KT}\ \isavar{{\isasymDelta}{\isadigit{2}}{\isachardot}{\kern0pt}{\isadigit{0}}}\ \isavar{Zt}}%
}%
\SNIP{Hybrids-Paper-Statements:thm:rim-KT-sub-0}{%
\isakeywordONE{thm}\isamarkupfalse%
\ rim{\isacharunderscore}{\kern0pt}KT{\isacharunderscore}{\kern0pt}sub%
\isanewline%
}%
\SNIP{Hybrids-Paper-Statements:thm:rim-KT-sub-1}{%
\isa{{\isasymlbrakk}\isaconst{rim{\isacharunderscore}{\kern0pt}KT}\ \isavar{{\isasymDelta}{\isacharprime}{\kern0pt}}\ \isavar{Y}{\isacharsemicolon}{\kern0pt}\ \isaconst{rim{\isacharunderscore}{\kern0pt}SubR}\ \isavar{{\isasymsigma}}\ \isavar{{\isasymDelta}}\ \isavar{{\isasymDelta}{\isacharprime}{\kern0pt}}{\isasymrbrakk}\ {\isasymLongrightarrow}\ \isaconst{rim{\isacharunderscore}{\kern0pt}KT}\ \isavar{{\isasymDelta}}\ {\isacharparenleft}{\kern0pt}\isaconst{gms{\isacharunderscore}{\kern0pt}subT}\ \isavar{{\isasymsigma}}\ \isavar{Y}{\isacharparenright}{\kern0pt}}%
}%
\SNIP{Hybrids-Paper-Statements:thm:rim-KTb-Fin-0}{%
\isakeywordONE{thm}\isamarkupfalse%
\ rim{\isacharunderscore}{\kern0pt}KTb{\isacharunderscore}{\kern0pt}Fin%
\isanewline%
}%
\SNIP{Hybrids-Paper-Statements:thm:rim-KTb-Fin-1}{%
\isa{\isaconst{rim{\isacharunderscore}{\kern0pt}KTb}\ \isavar{{\isasymDelta}}\ {\isacharparenleft}{\kern0pt}\isaconst{gmsFin}\ \isavar{n}{\isacharparenright}{\kern0pt}}%
}%
\SNIP{Hybrids-Paper-Statements:thm:rim-KTb-Id-0}{%
\isakeywordONE{thm}\isamarkupfalse%
\ rim{\isacharunderscore}{\kern0pt}KTb{\isacharunderscore}{\kern0pt}Id%
\isanewline%
}%
\SNIP{Hybrids-Paper-Statements:thm:rim-KTb-Id-1}{%
\isa{{\isasymlbrakk}\isaconst{rim{\isacharunderscore}{\kern0pt}KC}\ \isavar{{\isasymDelta}}{\isacharsemicolon}{\kern0pt}\ \isaconst{rim{\isacharunderscore}{\kern0pt}KTb}\ \isavar{{\isasymDelta}}\ \isavar{A}{\isacharsemicolon}{\kern0pt}\ \isaconst{rim{\isacharunderscore}{\kern0pt}EG}\ \isavar{{\isasymDelta}}\ \isavar{a}\ \isavar{A}{\isacharsemicolon}{\kern0pt}\ \isaconst{rim{\isacharunderscore}{\kern0pt}EG}\ \isavar{{\isasymDelta}}\ \isavar{b}\ \isavar{A}{\isasymrbrakk}\ {\isasymLongrightarrow}\ \isaconst{rim{\isacharunderscore}{\kern0pt}KTb}\ \isavar{{\isasymDelta}}\ {\isacharparenleft}{\kern0pt}\isaconst{gmsId}\ \isavar{A}\ \isavar{a}\ \isavar{b}{\isacharparenright}{\kern0pt}}%
}%
\SNIP{Hybrids-Paper-Statements:thm:rim-KTb-Nat-0}{%
\isakeywordONE{thm}\isamarkupfalse%
\ rim{\isacharunderscore}{\kern0pt}KTb{\isacharunderscore}{\kern0pt}Nat%
\isanewline%
}%
\SNIP{Hybrids-Paper-Statements:thm:rim-KTb-Nat-1}{%
\isa{\isaconst{rim{\isacharunderscore}{\kern0pt}KTb}\ \isavar{{\isasymDelta}}\ \isaconst{gmsNat}}%
}%
\SNIP{Hybrids-Paper-Statements:thm:rim-KTb-Pi-0}{%
\isakeywordONE{thm}\isamarkupfalse%
\ rim{\isacharunderscore}{\kern0pt}KTb{\isacharunderscore}{\kern0pt}Pi%
\isanewline%
}%
\SNIP{Hybrids-Paper-Statements:thm:rim-KTb-Pi-1}{%
\isa{{\isasymlbrakk}\isaconst{rim{\isacharunderscore}{\kern0pt}KC}\ \isavar{{\isasymDelta}}{\isacharsemicolon}{\kern0pt}\ \isaconst{rim{\isacharunderscore}{\kern0pt}KTb}\ \isavar{{\isasymDelta}}\ \isavar{X}{\isacharsemicolon}{\kern0pt}\ \isaconst{rim{\isacharunderscore}{\kern0pt}KTb}\ {\isacharparenleft}{\kern0pt}\isavar{X}\ {\isacharhash}{\kern0pt}\ \isavar{{\isasymDelta}}{\isacharparenright}{\kern0pt}\ \isavar{Y}{\isacharsemicolon}{\kern0pt}\ \isafree{adm}\ \isavar{X}{\isasymrbrakk}\ {\isasymLongrightarrow}\ \isaconst{rim{\isacharunderscore}{\kern0pt}KTb}\ \isavar{{\isasymDelta}}\ {\isacharparenleft}{\kern0pt}\isaconst{gmsPi}\ \isavar{X}\ \isavar{Y}{\isacharparenright}{\kern0pt}}%
}%
\SNIP{Hybrids-Paper-Statements:thm:rim-KTb-Plus-0}{%
\isakeywordONE{thm}\isamarkupfalse%
\ rim{\isacharunderscore}{\kern0pt}KTb{\isacharunderscore}{\kern0pt}Plus%
\isanewline%
}%
\SNIP{Hybrids-Paper-Statements:thm:rim-KTb-Plus-1}{%
\isa{{\isasymlbrakk}\isaconst{rim{\isacharunderscore}{\kern0pt}KC}\ \isavar{{\isasymDelta}}{\isacharsemicolon}{\kern0pt}\ \isaconst{rim{\isacharunderscore}{\kern0pt}KTb}\ \isavar{{\isasymDelta}}\ \isavar{A}{\isacharsemicolon}{\kern0pt}\ \isaconst{rim{\isacharunderscore}{\kern0pt}KTb}\ \isavar{{\isasymDelta}}\ \isavar{B}{\isasymrbrakk}\ {\isasymLongrightarrow}\ \isaconst{rim{\isacharunderscore}{\kern0pt}KTb}\ \isavar{{\isasymDelta}}\ {\isacharparenleft}{\kern0pt}\isaconst{gmsPlus}\ \isavar{A}\ \isavar{B}{\isacharparenright}{\kern0pt}}%
}%
\SNIP{Hybrids-Paper-Statements:thm:rim-KTb-Sig-0}{%
\isakeywordONE{thm}\isamarkupfalse%
\ rim{\isacharunderscore}{\kern0pt}KTb{\isacharunderscore}{\kern0pt}Sig%
\isanewline%
}%
\SNIP{Hybrids-Paper-Statements:thm:rim-KTb-Sig-1}{%
\isa{{\isasymlbrakk}\isaconst{rim{\isacharunderscore}{\kern0pt}KC}\ \isavar{{\isasymDelta}}{\isacharsemicolon}{\kern0pt}\ \isaconst{rim{\isacharunderscore}{\kern0pt}KTb}\ \isavar{{\isasymDelta}}\ \isavar{A}{\isacharsemicolon}{\kern0pt}\ \isaconst{rim{\isacharunderscore}{\kern0pt}KTb}\ {\isacharparenleft}{\kern0pt}\isavar{A}\ {\isacharhash}{\kern0pt}\ \isavar{{\isasymDelta}}{\isacharparenright}{\kern0pt}\ \isavar{B}{\isasymrbrakk}\ {\isasymLongrightarrow}\ \isaconst{rim{\isacharunderscore}{\kern0pt}KTb}\ \isavar{{\isasymDelta}}\ {\isacharparenleft}{\kern0pt}\isaconst{gmsSig}\ \isavar{A}\ \isavar{B}{\isacharparenright}{\kern0pt}}%
}%
\SNIP{Hybrids-Paper-Statements:thm:rim-KTb-refl-0}{%
\isakeywordONE{thm}\isamarkupfalse%
\ rim{\isacharunderscore}{\kern0pt}KTb{\isacharunderscore}{\kern0pt}refl%
\isanewline%
}%
\SNIP{Hybrids-Paper-Statements:thm:rim-KTb-refl-1}{%
\isa{{\isasymlbrakk}\isaconst{rim{\isacharunderscore}{\kern0pt}KTb}\ \isavar{{\isasymDelta}}\ \isavar{X}{\isacharsemicolon}{\kern0pt}\ \isaconst{rim{\isacharunderscore}{\kern0pt}Rel}\ \isavar{{\isasymTheta}}\ \isavar{{\isasymDelta}}\ \isavar{{\isasymtau}}\ \isavar{{\isasymrho}}\ \isavar{{\isasymtau}}\ \isavar{{\isasymrho}}{\isacharsemicolon}{\kern0pt}\ \isavar{{\isasymTheta}}\ {\isasymturnstile}\ \isavar{z}\ \isactrlbold N{\isacharsemicolon}{\kern0pt}\ \isavar{{\isasymTheta}}\ {\isasymturnstile}\ \isavar{z{\isacharprime}{\kern0pt}}\ \isactrlbold N{\isacharsemicolon}{\kern0pt}\ \isavar{{\isasymTheta}}\ {\isasymturnstile}\ \isaconst{rim{\isacharunderscore}{\kern0pt}per}\ \isafree{imp}\ \isavar{X}\ \isavar{{\isasymtau}}\ \isavar{{\isasymrho}}\ \isavar{z}\ \isavar{z{\isacharprime}{\kern0pt}}{\isasymrbrakk}\ {\isasymLongrightarrow}\ \isavar{{\isasymTheta}}\ {\isasymturnstile}\ \isaconst{rim{\isacharunderscore}{\kern0pt}per}\ \isafree{imp}\ \isavar{X}\ \isavar{{\isasymtau}}\ \isavar{{\isasymrho}}\ \isavar{z}\ \isavar{z}}%
}%
\SNIP{Hybrids-Paper-Statements:thm:rim-KTb-sub-0}{%
\isakeywordONE{thm}\isamarkupfalse%
\ rim{\isacharunderscore}{\kern0pt}KTb{\isacharunderscore}{\kern0pt}sub%
\isanewline%
}%
\SNIP{Hybrids-Paper-Statements:thm:rim-KTb-sub-1}{%
\isa{{\isasymlbrakk}\isaconst{rim{\isacharunderscore}{\kern0pt}KTb}\ \isavar{{\isasymDelta}{\isacharprime}{\kern0pt}}\ \isavar{Y}{\isacharsemicolon}{\kern0pt}\ \isaconst{rim{\isacharunderscore}{\kern0pt}SubR}\ \isavar{{\isasymsigma}}\ \isavar{{\isasymDelta}}\ \isavar{{\isasymDelta}{\isacharprime}{\kern0pt}}{\isasymrbrakk}\ {\isasymLongrightarrow}\ \isaconst{rim{\isacharunderscore}{\kern0pt}KTb}\ \isavar{{\isasymDelta}}\ {\isacharparenleft}{\kern0pt}\isaconst{gms{\isacharunderscore}{\kern0pt}subT}\ \isavar{{\isasymsigma}}\ \isavar{Y}{\isacharparenright}{\kern0pt}}%
}%
\SNIP{Hybrids-Paper-Statements:thm:rim-KZ-of-ez-0}{%
\isakeywordONE{thm}\isamarkupfalse%
\ rim{\isacharunderscore}{\kern0pt}KZ{\isacharunderscore}{\kern0pt}of{\isacharunderscore}{\kern0pt}ez%
\isanewline%
}%
\SNIP{Hybrids-Paper-Statements:thm:rim-KZ-of-ez-1}{%
\isa{\isaconst{rim{\isacharunderscore}{\kern0pt}sEE}\ {\isacharparenleft}{\kern0pt}\isavar{Zm}\ {\isacharhash}{\kern0pt}\ \isaconst{gmsNat}\ {\isacharhash}{\kern0pt}\ \isavar{{\isasymDelta}}{\isacharparenright}{\kern0pt}\ \isavar{z}\ \isavar{z{\isacharprime}{\kern0pt}}\ \isavar{Wt}\ {\isasymLongrightarrow}\ \isaconst{rim{\isacharunderscore}{\kern0pt}KT}\ {\isacharparenleft}{\kern0pt}\isaconst{gmsNat}\ {\isacharhash}{\kern0pt}\ \isavar{{\isasymDelta}}{\isacharparenright}{\kern0pt}\ \isavar{Zm}}%
}%
\SNIP{Hybrids-Paper-Statements:thm:rim-N01-E-0}{%
\isakeywordONE{thm}\isamarkupfalse%
\ rim{\isacharunderscore}{\kern0pt}N{\isadigit{0}}{\isadigit{1}}{\isacharunderscore}{\kern0pt}E%
\isanewline%
}%
\SNIP{Hybrids-Paper-Statements:thm:rim-N01-E-1}{%
\isa{{\isasymlbrakk}\isavar{{\isasymTheta}}\ {\isasymturnstile}\ \isaconst{rga{\isachardot}{\kern0pt}dper}\ \isaconst{DN}\ {\isacharparenleft}{\kern0pt}\isaconst{rga{\isachardot}{\kern0pt}cmNum}\ \isactrlbold {\isadigit{0}}{\isacharparenright}{\kern0pt}\ {\isacharparenleft}{\kern0pt}\isaconst{rga{\isachardot}{\kern0pt}cmApp}\ \isaconst{rga{\isachardot}{\kern0pt}cmSuc}\ {\isacharparenleft}{\kern0pt}\isaconst{rga{\isachardot}{\kern0pt}cmNum}\ \isactrlbold {\isadigit{0}}{\isacharparenright}{\kern0pt}{\isacharparenright}{\kern0pt}{\isacharsemicolon}{\kern0pt}\ \isafree{W}\ \isavar{c}{\isasymrbrakk}\ {\isasymLongrightarrow}\ \isavar{{\isasymTheta}}\ {\isasymturnstile}\ \isavar{c}}%
}%
\SNIP{Hybrids-Paper-Statements:thm:rim-Rel-L-0}{%
\isakeywordONE{thm}\isamarkupfalse%
\ rim{\isacharunderscore}{\kern0pt}Rel{\isacharunderscore}{\kern0pt}L%
\isanewline%
}%
\SNIP{Hybrids-Paper-Statements:thm:rim-Rel-L-1}{%
\isa{{\isasymlbrakk}\isaconst{rim{\isacharunderscore}{\kern0pt}Rel}\ \isavar{{\isasymTheta}}\ \isavar{{\isasymDelta}}\ \isavar{{\isasymtau}}\ \isavar{{\isasymrho}}\ \isavar{{\isasymtau}{\isacharprime}{\kern0pt}}\ \isavar{{\isasymrho}{\isacharprime}{\kern0pt}}{\isacharsemicolon}{\kern0pt}\ {\isasymAnd}\isabound{{\isasymphi}}{\isachardot}{\kern0pt}\ \isavar{{\isasymTheta}}\ {\isasymturnstile}\ \isabound{{\isasymphi}}\ {\isasymLongrightarrow}\ \isavar{{\isasymTheta}{\isacharprime}{\kern0pt}}\ {\isasymturnstile}\ \isaconst{lift}\ {\isadigit{0}}\ \isavar{k}\ \isabound{{\isasymphi}}{\isasymrbrakk}\ {\isasymLongrightarrow}\ \isaconst{rim{\isacharunderscore}{\kern0pt}Rel}\ \isavar{{\isasymTheta}{\isacharprime}{\kern0pt}}\ \isavar{{\isasymDelta}}\ \isavar{{\isasymtau}}\ {\isacharparenleft}{\kern0pt}\isaconst{map}\ {\isacharparenleft}{\kern0pt}\isaconst{lift}\ {\isadigit{0}}\ \isavar{k}{\isacharparenright}{\kern0pt}\ \isavar{{\isasymrho}}{\isacharparenright}{\kern0pt}\ \isavar{{\isasymtau}{\isacharprime}{\kern0pt}}\ {\isacharparenleft}{\kern0pt}\isaconst{map}\ {\isacharparenleft}{\kern0pt}\isaconst{lift}\ {\isadigit{0}}\ \isavar{k}{\isacharparenright}{\kern0pt}\ \isavar{{\isasymrho}{\isacharprime}{\kern0pt}}{\isacharparenright}{\kern0pt}}%
}%
\SNIP{Hybrids-Paper-Statements:thm:rim-Rel-NatCons-0}{%
\isakeywordONE{thm}\isamarkupfalse%
\ rim{\isacharunderscore}{\kern0pt}Rel{\isacharunderscore}{\kern0pt}NatCons%
\isanewline%
}%
\SNIP{Hybrids-Paper-Statements:thm:rim-Rel-NatCons-1}{%
\isa{{\isasymlbrakk}\isaconst{rim{\isacharunderscore}{\kern0pt}RelP}\ \isavar{{\isasymTheta}}\ \isavar{{\isasymDelta}}\ \isavar{{\isasymtau}}\ \isavar{{\isasymrho}}\ \isavar{{\isasymtau}{\isacharprime}{\kern0pt}}\ \isavar{{\isasymrho}{\isacharprime}{\kern0pt}}{\isacharsemicolon}{\kern0pt}\ \isaconst{rim{\isacharunderscore}{\kern0pt}envN}\ \isavar{{\isasymTheta}}\ \isavar{{\isasymrho}}{\isacharsemicolon}{\kern0pt}\ \isaconst{rim{\isacharunderscore}{\kern0pt}envN}\ \isavar{{\isasymTheta}}\ \isavar{{\isasymrho}{\isacharprime}{\kern0pt}}{\isacharsemicolon}{\kern0pt}\ \isavar{{\isasymTheta}}\ {\isasymturnstile}\ \isaconst{rga{\isachardot}{\kern0pt}dper}\ \isaconst{DN}\ {\isacharparenleft}{\kern0pt}\isaconst{rga{\isachardot}{\kern0pt}gmkC}\ {\isacharparenleft}{\kern0pt}\isavar{{\isasymsigma}}\ {\isadigit{0}}{\isacharparenright}{\kern0pt}\ \isavar{{\isasymrho}}{\isacharparenright}{\kern0pt}\ {\isacharparenleft}{\kern0pt}\isaconst{rga{\isachardot}{\kern0pt}gmkC}\ {\isacharparenleft}{\kern0pt}\isavar{{\isasymsigma}{\isacharprime}{\kern0pt}}\ {\isadigit{0}}{\isacharparenright}{\kern0pt}\ \isavar{{\isasymrho}{\isacharprime}{\kern0pt}}{\isacharparenright}{\kern0pt}{\isacharsemicolon}{\kern0pt}\ \isaconst{rim{\isacharunderscore}{\kern0pt}RelP}\ \isavar{{\isasymTheta}}\ \isavar{{\isasymDelta}}\ {\isacharparenleft}{\kern0pt}{\isasymlambda}\isabound{j}{\isachardot}{\kern0pt}\ \isavar{{\isasymsigma}}\ {\isacharparenleft}{\kern0pt}\isaconst{Suc}\ \isabound{j}{\isacharparenright}{\kern0pt}{\isacharparenright}{\kern0pt}\ \isavar{{\isasymrho}}\ {\isacharparenleft}{\kern0pt}{\isasymlambda}\isabound{j}{\isachardot}{\kern0pt}\ \isavar{{\isasymsigma}{\isacharprime}{\kern0pt}}\ {\isacharparenleft}{\kern0pt}\isaconst{Suc}\ \isabound{j}{\isacharparenright}{\kern0pt}{\isacharparenright}{\kern0pt}\ \isavar{{\isasymrho}{\isacharprime}{\kern0pt}}\ {\isacharequal}{\kern0pt}\ \isaconst{rim{\isacharunderscore}{\kern0pt}RelP}\ \isavar{{\isasymTheta}}\ \isavar{{\isasymDelta}}\ \isavar{{\isasymtau}}\ \isavar{{\isasymrho}}\ \isavar{{\isasymtau}{\isacharprime}{\kern0pt}}\ \isavar{{\isasymrho}{\isacharprime}{\kern0pt}}{\isasymrbrakk}\ {\isasymLongrightarrow}\ \isaconst{rim{\isacharunderscore}{\kern0pt}Rel}\ \isavar{{\isasymTheta}}\ {\isacharparenleft}{\kern0pt}\isaconst{gmsNat}\ {\isacharhash}{\kern0pt}\ \isavar{{\isasymDelta}}{\isacharparenright}{\kern0pt}\ \isavar{{\isasymsigma}}\ \isavar{{\isasymrho}}\ \isavar{{\isasymsigma}{\isacharprime}{\kern0pt}}\ \isavar{{\isasymrho}{\isacharprime}{\kern0pt}}}%
}%
\SNIP{Hybrids-Paper-Statements:thm:rim-Rel-ZInl-0}{%
\isakeywordONE{thm}\isamarkupfalse%
\ rim{\isacharunderscore}{\kern0pt}Rel{\isacharunderscore}{\kern0pt}ZInl%
\isanewline%
}%
\SNIP{Hybrids-Paper-Statements:thm:rim-Rel-ZInl-1}{%
\isa{{\isasymlbrakk}\isaconst{rim{\isacharunderscore}{\kern0pt}KT}\ \isavar{{\isasymDelta}}\ \isavar{X}{\isacharsemicolon}{\kern0pt}\ \isaconst{rim{\isacharunderscore}{\kern0pt}Rel}\ \isavar{{\isasymTheta}}\ \isavar{{\isasymDelta}}\ \isavar{{\isasymtau}}\ \isavar{{\isasymrho}}\ \isavar{{\isasymtau}}\ \isavar{{\isasymrho}}{\isacharsemicolon}{\kern0pt}\ \isavar{{\isasymTheta}}\ {\isasymturnstile}\ \isavar{w}\ \isactrlbold N{\isacharsemicolon}{\kern0pt}\ \isavar{{\isasymTheta}}\ {\isasymturnstile}\ \isaconst{rga{\isachardot}{\kern0pt}cmVal}\ {\isacharparenleft}{\kern0pt}\isaconst{rga{\isachardot}{\kern0pt}dfP{\isadigit{0}}}\ \isavar{w}{\isacharparenright}{\kern0pt}\ \isactrlbold {\isadigit{0}}{\isacharsemicolon}{\kern0pt}\ \isavar{{\isasymTheta}}\ {\isasymturnstile}\ \isaconst{rim{\isacharunderscore}{\kern0pt}per}\ \isafree{imp}\ \isavar{X}\ \isavar{{\isasymtau}}\ \isavar{{\isasymrho}}\ {\isacharparenleft}{\kern0pt}\isaconst{rga{\isachardot}{\kern0pt}dfP{\isadigit{1}}}\ \isavar{w}{\isacharparenright}{\kern0pt}\ {\isacharparenleft}{\kern0pt}\isaconst{rga{\isachardot}{\kern0pt}dfP{\isadigit{1}}}\ \isavar{w}{\isacharparenright}{\kern0pt}{\isacharsemicolon}{\kern0pt}\ \isaconst{rga{\isachardot}{\kern0pt}gmkC}\ \isavar{sv}\ \isavar{{\isasymrho}}\ {\isacharequal}{\kern0pt}\ \isavar{w}{\isasymrbrakk}\ {\isasymLongrightarrow}\ \isaconst{rim{\isacharunderscore}{\kern0pt}Rel}\ \isavar{{\isasymTheta}}\ {\isacharparenleft}{\kern0pt}\isaconst{gmsPlus}\ \isavar{X}\ \isavar{Y}\ {\isacharhash}{\kern0pt}\ \isavar{{\isasymDelta}}{\isacharparenright}{\kern0pt}\ {\isacharparenleft}{\kern0pt}\isaconst{case{\isacharunderscore}{\kern0pt}nat}\ {\isacharparenleft}{\kern0pt}\isaconst{gmsInl}\ {\isacharparenleft}{\kern0pt}\isaconst{gmsV}\ {\isadigit{0}}{\isacharparenright}{\kern0pt}{\isacharparenright}{\kern0pt}\ {\isacharparenleft}{\kern0pt}{\isasymlambda}\isabound{i}{\isachardot}{\kern0pt}\ \isaconst{gms{\isacharunderscore}{\kern0pt}liftO}\ {\isacharparenleft}{\kern0pt}\isavar{{\isasymtau}}\ \isabound{i}{\isacharparenright}{\kern0pt}{\isacharparenright}{\kern0pt}{\isacharparenright}{\kern0pt}\ {\isacharparenleft}{\kern0pt}\isaconst{rga{\isachardot}{\kern0pt}dfP{\isadigit{1}}}\ \isavar{w}\ {\isacharhash}{\kern0pt}\ \isavar{{\isasymrho}}{\isacharparenright}{\kern0pt}\ {\isacharparenleft}{\kern0pt}\isaconst{case{\isacharunderscore}{\kern0pt}nat}\ \isavar{sv}\ \isavar{{\isasymtau}}{\isacharparenright}{\kern0pt}\ \isavar{{\isasymrho}}}%
}%
\SNIP{Hybrids-Paper-Statements:thm:rim-Rel-ZInr-0}{%
\isakeywordONE{thm}\isamarkupfalse%
\ rim{\isacharunderscore}{\kern0pt}Rel{\isacharunderscore}{\kern0pt}ZInr%
\isanewline%
}%
\SNIP{Hybrids-Paper-Statements:thm:rim-Rel-ZInr-1}{%
\isa{{\isasymlbrakk}\isaconst{rim{\isacharunderscore}{\kern0pt}KT}\ \isavar{{\isasymDelta}}\ \isavar{Y}{\isacharsemicolon}{\kern0pt}\ \isaconst{rim{\isacharunderscore}{\kern0pt}Rel}\ \isavar{{\isasymTheta}}\ \isavar{{\isasymDelta}}\ \isavar{{\isasymtau}}\ \isavar{{\isasymrho}}\ \isavar{{\isasymtau}}\ \isavar{{\isasymrho}}{\isacharsemicolon}{\kern0pt}\ \isavar{{\isasymTheta}}\ {\isasymturnstile}\ \isavar{w}\ \isactrlbold N{\isacharsemicolon}{\kern0pt}\ \isavar{{\isasymTheta}}\ {\isasymturnstile}\ \isaconst{rga{\isachardot}{\kern0pt}cmVal}\ {\isacharparenleft}{\kern0pt}\isaconst{rga{\isachardot}{\kern0pt}dfP{\isadigit{0}}}\ \isavar{w}{\isacharparenright}{\kern0pt}\ {\isacharparenleft}{\kern0pt}\isactrlbold S\ \isactrlbold {\isadigit{0}}{\isacharparenright}{\kern0pt}{\isacharsemicolon}{\kern0pt}\ \isavar{{\isasymTheta}}\ {\isasymturnstile}\ \isaconst{rim{\isacharunderscore}{\kern0pt}per}\ \isafree{imp}\ \isavar{Y}\ \isavar{{\isasymtau}}\ \isavar{{\isasymrho}}\ {\isacharparenleft}{\kern0pt}\isaconst{rga{\isachardot}{\kern0pt}dfP{\isadigit{1}}}\ \isavar{w}{\isacharparenright}{\kern0pt}\ {\isacharparenleft}{\kern0pt}\isaconst{rga{\isachardot}{\kern0pt}dfP{\isadigit{1}}}\ \isavar{w}{\isacharparenright}{\kern0pt}{\isacharsemicolon}{\kern0pt}\ \isaconst{rga{\isachardot}{\kern0pt}gmkC}\ \isavar{sv}\ \isavar{{\isasymrho}}\ {\isacharequal}{\kern0pt}\ \isavar{w}{\isasymrbrakk}\ {\isasymLongrightarrow}\ \isaconst{rim{\isacharunderscore}{\kern0pt}Rel}\ \isavar{{\isasymTheta}}\ {\isacharparenleft}{\kern0pt}\isaconst{gmsPlus}\ \isavar{X}\ \isavar{Y}\ {\isacharhash}{\kern0pt}\ \isavar{{\isasymDelta}}{\isacharparenright}{\kern0pt}\ {\isacharparenleft}{\kern0pt}\isaconst{case{\isacharunderscore}{\kern0pt}nat}\ {\isacharparenleft}{\kern0pt}\isaconst{gmsInr}\ {\isacharparenleft}{\kern0pt}\isaconst{gmsV}\ {\isadigit{0}}{\isacharparenright}{\kern0pt}{\isacharparenright}{\kern0pt}\ {\isacharparenleft}{\kern0pt}{\isasymlambda}\isabound{i}{\isachardot}{\kern0pt}\ \isaconst{gms{\isacharunderscore}{\kern0pt}liftO}\ {\isacharparenleft}{\kern0pt}\isavar{{\isasymtau}}\ \isabound{i}{\isacharparenright}{\kern0pt}{\isacharparenright}{\kern0pt}{\isacharparenright}{\kern0pt}\ {\isacharparenleft}{\kern0pt}\isaconst{rga{\isachardot}{\kern0pt}dfP{\isadigit{1}}}\ \isavar{w}\ {\isacharhash}{\kern0pt}\ \isavar{{\isasymrho}}{\isacharparenright}{\kern0pt}\ {\isacharparenleft}{\kern0pt}\isaconst{case{\isacharunderscore}{\kern0pt}nat}\ \isavar{sv}\ \isavar{{\isasymtau}}{\isacharparenright}{\kern0pt}\ \isavar{{\isasymrho}}}%
}%
\SNIP{Hybrids-Paper-Statements:thm:rim-Rel-ZPair-0}{%
\isakeywordONE{thm}\isamarkupfalse%
\ rim{\isacharunderscore}{\kern0pt}Rel{\isacharunderscore}{\kern0pt}ZPair%
\isanewline%
}%
\SNIP{Hybrids-Paper-Statements:thm:rim-Rel-ZPair-1}{%
\isa{{\isasymlbrakk}\isaconst{rim{\isacharunderscore}{\kern0pt}KT}\ \isavar{{\isasymDelta}}\ \isavar{A}{\isacharsemicolon}{\kern0pt}\ \isaconst{rim{\isacharunderscore}{\kern0pt}KT}\ {\isacharparenleft}{\kern0pt}\isavar{A}\ {\isacharhash}{\kern0pt}\ \isavar{{\isasymDelta}}{\isacharparenright}{\kern0pt}\ \isavar{B}{\isacharsemicolon}{\kern0pt}\ \isaconst{rim{\isacharunderscore}{\kern0pt}Rel}\ \isavar{{\isasymTheta}}\ \isavar{{\isasymDelta}}\ \isavar{{\isasymtau}}\ \isavar{{\isasymrho}}\ \isavar{{\isasymtau}}\ \isavar{{\isasymrho}}{\isacharsemicolon}{\kern0pt}\ \isavar{{\isasymTheta}}\ {\isasymturnstile}\ \isaconst{rim{\isacharunderscore}{\kern0pt}per}\ \isafree{imp}\ {\isacharparenleft}{\kern0pt}\isaconst{gmsSig}\ \isavar{A}\ \isavar{B}{\isacharparenright}{\kern0pt}\ \isavar{{\isasymtau}}\ \isavar{{\isasymrho}}\ \isavar{w}\ \isavar{w{\isacharprime}{\kern0pt}}{\isacharsemicolon}{\kern0pt}\ \isavar{{\isasymTheta}}\ {\isasymturnstile}\ \isavar{w}\ \isactrlbold N{\isacharsemicolon}{\kern0pt}\ \isavar{{\isasymTheta}}\ {\isasymturnstile}\ \isavar{w{\isacharprime}{\kern0pt}}\ \isactrlbold N{\isacharsemicolon}{\kern0pt}\ \isaconst{rga{\isachardot}{\kern0pt}gmkC}\ \isavar{sv}\ \isavar{{\isasymrho}}\ {\isacharequal}{\kern0pt}\ \isavar{w{\isacharprime}{\kern0pt}}{\isasymrbrakk}\ {\isasymLongrightarrow}\ \isaconst{rim{\isacharunderscore}{\kern0pt}Rel}\ \isavar{{\isasymTheta}}\ {\isacharparenleft}{\kern0pt}\isaconst{gmsSig}\ \isavar{A}\ \isavar{B}\ {\isacharhash}{\kern0pt}\ \isavar{{\isasymDelta}}{\isacharparenright}{\kern0pt}\ {\isacharparenleft}{\kern0pt}\isaconst{case{\isacharunderscore}{\kern0pt}nat}\ {\isacharparenleft}{\kern0pt}\isaconst{gmsPair}\ {\isacharparenleft}{\kern0pt}\isaconst{gmsV}\ {\isacharparenleft}{\kern0pt}\isaconst{Suc}\ {\isadigit{0}}{\isacharparenright}{\kern0pt}{\isacharparenright}{\kern0pt}\ {\isacharparenleft}{\kern0pt}\isaconst{gmsV}\ {\isadigit{0}}{\isacharparenright}{\kern0pt}{\isacharparenright}{\kern0pt}\ {\isacharparenleft}{\kern0pt}{\isasymlambda}\isabound{i}{\isachardot}{\kern0pt}\ \isaconst{gms{\isacharunderscore}{\kern0pt}liftO}\ {\isacharparenleft}{\kern0pt}\isaconst{gms{\isacharunderscore}{\kern0pt}liftO}\ {\isacharparenleft}{\kern0pt}\isavar{{\isasymtau}}\ \isabound{i}{\isacharparenright}{\kern0pt}{\isacharparenright}{\kern0pt}{\isacharparenright}{\kern0pt}{\isacharparenright}{\kern0pt}\ {\isacharparenleft}{\kern0pt}\isaconst{rga{\isachardot}{\kern0pt}dfP{\isadigit{1}}}\ \isavar{w}\ {\isacharhash}{\kern0pt}\ \isaconst{rga{\isachardot}{\kern0pt}dfP{\isadigit{0}}}\ \isavar{w}\ {\isacharhash}{\kern0pt}\ \isavar{{\isasymrho}}{\isacharparenright}{\kern0pt}\ {\isacharparenleft}{\kern0pt}\isaconst{case{\isacharunderscore}{\kern0pt}nat}\ \isavar{sv}\ \isavar{{\isasymtau}}{\isacharparenright}{\kern0pt}\ \isavar{{\isasymrho}}}%
}%
\SNIP{Hybrids-Paper-Statements:thm:rim-Rel-inst-0}{%
\isakeywordONE{thm}\isamarkupfalse%
\ rim{\isacharunderscore}{\kern0pt}Rel{\isacharunderscore}{\kern0pt}inst%
\isanewline%
}%
\SNIP{Hybrids-Paper-Statements:thm:rim-Rel-inst-1}{%
\isa{{\isasymlbrakk}\isaconst{rim{\isacharunderscore}{\kern0pt}KTb}\ \isavar{{\isasymDelta}}\ \isavar{X}{\isacharsemicolon}{\kern0pt}\ \isaconst{rim{\isacharunderscore}{\kern0pt}Rel}\ \isavar{{\isasymTheta}}\ \isavar{{\isasymDelta}}\ \isavar{{\isasymtau}}\ \isavar{{\isasymrho}}\ \isavar{{\isasymtau}}\ \isavar{{\isasymrho}}{\isacharsemicolon}{\kern0pt}\ \isavar{{\isasymTheta}}\ {\isasymturnstile}\ \isaconst{rim{\isacharunderscore}{\kern0pt}per}\ \isafree{imp}\ \isavar{X}\ \isavar{{\isasymtau}}\ \isavar{{\isasymrho}}\ {\isacharparenleft}{\kern0pt}\isaconst{rga{\isachardot}{\kern0pt}gmkC}\ {\isacharparenleft}{\kern0pt}\isaconst{gms{\isacharunderscore}{\kern0pt}subO}\ \isavar{{\isasymtau}}\ \isavar{x}{\isacharparenright}{\kern0pt}\ \isavar{{\isasymrho}}{\isacharparenright}{\kern0pt}\ {\isacharparenleft}{\kern0pt}\isaconst{rga{\isachardot}{\kern0pt}gmkC}\ {\isacharparenleft}{\kern0pt}\isaconst{gms{\isacharunderscore}{\kern0pt}subO}\ \isavar{{\isasymtau}}\ \isavar{x}{\isacharparenright}{\kern0pt}\ \isavar{{\isasymrho}}{\isacharparenright}{\kern0pt}{\isasymrbrakk}\ {\isasymLongrightarrow}\ \isaconst{rim{\isacharunderscore}{\kern0pt}Rel}\ \isavar{{\isasymTheta}}\ {\isacharparenleft}{\kern0pt}\isavar{X}\ {\isacharhash}{\kern0pt}\ \isavar{{\isasymDelta}}{\isacharparenright}{\kern0pt}\ {\isacharparenleft}{\kern0pt}\isaconst{gms{\isacharunderscore}{\kern0pt}upS}\ \isavar{{\isasymtau}}{\isacharparenright}{\kern0pt}\ {\isacharparenleft}{\kern0pt}\isaconst{rga{\isachardot}{\kern0pt}gmkC}\ {\isacharparenleft}{\kern0pt}\isaconst{gms{\isacharunderscore}{\kern0pt}subO}\ \isavar{{\isasymtau}}\ \isavar{x}{\isacharparenright}{\kern0pt}\ \isavar{{\isasymrho}}\ {\isacharhash}{\kern0pt}\ \isavar{{\isasymrho}}{\isacharparenright}{\kern0pt}\ {\isacharparenleft}{\kern0pt}\isaconst{case{\isacharunderscore}{\kern0pt}nat}\ {\isacharparenleft}{\kern0pt}\isaconst{gms{\isacharunderscore}{\kern0pt}subO}\ \isavar{{\isasymtau}}\ \isavar{x}{\isacharparenright}{\kern0pt}\ \isavar{{\isasymtau}}{\isacharparenright}{\kern0pt}\ \isavar{{\isasymrho}}}%
}%
\SNIP{Hybrids-Paper-Statements:thm:rim-Rel-props-0}{%
\isakeywordONE{thm}\isamarkupfalse%
\ rim{\isacharunderscore}{\kern0pt}Rel{\isacharunderscore}{\kern0pt}props%
\isanewline%
}%
\SNIP{Hybrids-Paper-Statements:thm:rim-Rel-props-1}{%
\isa{{\isasymlbrakk}\isaconst{rim{\isacharunderscore}{\kern0pt}KC}\ \isavar{{\isasymDelta}}{\isacharsemicolon}{\kern0pt}\ \isaconst{rim{\isacharunderscore}{\kern0pt}Rel}\ \isavar{{\isasymTheta}}\ \isavar{{\isasymDelta}}\ \isavar{{\isasymtau}}\ \isavar{{\isasymrho}}\ \isavar{{\isasymtau}{\isacharprime}{\kern0pt}}\ \isavar{{\isasymrho}{\isacharprime}{\kern0pt}}{\isasymrbrakk}\ {\isasymLongrightarrow}\ \isaconst{rim{\isacharunderscore}{\kern0pt}Rel}\ \isavar{{\isasymTheta}}\ \isavar{{\isasymDelta}}\ \isavar{{\isasymtau}{\isacharprime}{\kern0pt}}\ \isavar{{\isasymrho}{\isacharprime}{\kern0pt}}\ \isavar{{\isasymtau}}\ \isavar{{\isasymrho}}\ {\isasymand}\ \isaconst{rim{\isacharunderscore}{\kern0pt}Rel}\ \isavar{{\isasymTheta}}\ \isavar{{\isasymDelta}}\ \isavar{{\isasymtau}}\ \isavar{{\isasymrho}}\ \isavar{{\isasymtau}}\ \isavar{{\isasymrho}}\ {\isasymand}\ \isaconst{rim{\isacharunderscore}{\kern0pt}Rel}\ \isavar{{\isasymTheta}}\ \isavar{{\isasymDelta}}\ \isavar{{\isasymtau}{\isacharprime}{\kern0pt}}\ \isavar{{\isasymrho}{\isacharprime}{\kern0pt}}\ \isavar{{\isasymtau}{\isacharprime}{\kern0pt}}\ \isavar{{\isasymrho}{\isacharprime}{\kern0pt}}}%
}%
\SNIP{Hybrids-Paper-Statements:thm:rim-Rel-reflL-0}{%
\isakeywordONE{thm}\isamarkupfalse%
\ rim{\isacharunderscore}{\kern0pt}Rel{\isacharunderscore}{\kern0pt}reflL%
\isanewline%
}%
\SNIP{Hybrids-Paper-Statements:thm:rim-Rel-reflL-1}{%
\isa{{\isasymlbrakk}\isaconst{rim{\isacharunderscore}{\kern0pt}KC}\ \isavar{{\isasymDelta}}{\isacharsemicolon}{\kern0pt}\ \isaconst{rim{\isacharunderscore}{\kern0pt}Rel}\ \isavar{{\isasymTheta}}\ \isavar{{\isasymDelta}}\ \isavar{{\isasymtau}}\ \isavar{{\isasymrho}}\ \isavar{{\isasymtau}{\isacharprime}{\kern0pt}}\ \isavar{{\isasymrho}{\isacharprime}{\kern0pt}}{\isasymrbrakk}\ {\isasymLongrightarrow}\ \isaconst{rim{\isacharunderscore}{\kern0pt}Rel}\ \isavar{{\isasymTheta}}\ \isavar{{\isasymDelta}}\ \isavar{{\isasymtau}}\ \isavar{{\isasymrho}}\ \isavar{{\isasymtau}}\ \isavar{{\isasymrho}}}%
}%
\SNIP{Hybrids-Paper-Statements:thm:rim-Rel-up-0}{%
\isakeywordONE{thm}\isamarkupfalse%
\ rim{\isacharunderscore}{\kern0pt}Rel{\isacharunderscore}{\kern0pt}up%
\isanewline%
}%
\SNIP{Hybrids-Paper-Statements:thm:rim-Rel-up-1}{%
\isa{{\isasymlbrakk}\isaconst{rim{\isacharunderscore}{\kern0pt}Rel}\ \isavar{{\isasymTheta}}\ \isavar{{\isasymDelta}}\ \isavar{{\isasymtau}}\ \isavar{{\isasymrho}}\ \isavar{{\isasymtau}{\isacharprime}{\kern0pt}}\ \isavar{{\isasymrho}{\isacharprime}{\kern0pt}}{\isacharsemicolon}{\kern0pt}\ \isavar{{\isasymTheta}}\ {\isasymturnstile}\ \isaconst{rim{\isacharunderscore}{\kern0pt}per}\ \isafree{imp}\ \isavar{X}\ \isavar{{\isasymtau}}\ \isavar{{\isasymrho}}\ \isavar{x}\ \isavar{x{\isacharprime}{\kern0pt}}{\isacharsemicolon}{\kern0pt}\ \isavar{{\isasymTheta}}\ {\isasymturnstile}\ \isavar{x}\ \isactrlbold N{\isacharsemicolon}{\kern0pt}\ \isavar{{\isasymTheta}}\ {\isasymturnstile}\ \isavar{x{\isacharprime}{\kern0pt}}\ \isactrlbold N{\isasymrbrakk}\ {\isasymLongrightarrow}\ \isaconst{rim{\isacharunderscore}{\kern0pt}Rel}\ \isavar{{\isasymTheta}}\ {\isacharparenleft}{\kern0pt}\isavar{X}\ {\isacharhash}{\kern0pt}\ \isavar{{\isasymDelta}}{\isacharparenright}{\kern0pt}\ {\isacharparenleft}{\kern0pt}\isaconst{gms{\isacharunderscore}{\kern0pt}upS}\ \isavar{{\isasymtau}}{\isacharparenright}{\kern0pt}\ {\isacharparenleft}{\kern0pt}\isavar{x}\ {\isacharhash}{\kern0pt}\ \isavar{{\isasymrho}}{\isacharparenright}{\kern0pt}\ {\isacharparenleft}{\kern0pt}\isaconst{gms{\isacharunderscore}{\kern0pt}upS}\ \isavar{{\isasymtau}{\isacharprime}{\kern0pt}}{\isacharparenright}{\kern0pt}\ {\isacharparenleft}{\kern0pt}\isavar{x{\isacharprime}{\kern0pt}}\ {\isacharhash}{\kern0pt}\ \isavar{{\isasymrho}{\isacharprime}{\kern0pt}}{\isacharparenright}{\kern0pt}}%
}%
\SNIP{Hybrids-Paper-Statements:thm:rim-SubR-inst-0}{%
\isakeywordONE{thm}\isamarkupfalse%
\ rim{\isacharunderscore}{\kern0pt}SubR{\isacharunderscore}{\kern0pt}inst%
\isanewline%
}%
\SNIP{Hybrids-Paper-Statements:thm:rim-SubR-inst-1}{%
\isa{\isaconst{rim{\isacharunderscore}{\kern0pt}sE}\ \isavar{{\isasymDelta}}\ \isavar{x}\ \isavar{X}\ {\isasymLongrightarrow}\ \isaconst{rim{\isacharunderscore}{\kern0pt}SubR}\ {\isacharparenleft}{\kern0pt}\isaconst{case{\isacharunderscore}{\kern0pt}nat}\ \isavar{x}\ \isaconst{gmsV}{\isacharparenright}{\kern0pt}\ \isavar{{\isasymDelta}}\ {\isacharparenleft}{\kern0pt}\isavar{X}\ {\isacharhash}{\kern0pt}\ \isavar{{\isasymDelta}}{\isacharparenright}{\kern0pt}}%
}%
\SNIP{Hybrids-Paper-Statements:thm:rim-SubR-wk-0}{%
\isakeywordONE{thm}\isamarkupfalse%
\ rim{\isacharunderscore}{\kern0pt}SubR{\isacharunderscore}{\kern0pt}wk%
\isanewline%
}%
\SNIP{Hybrids-Paper-Statements:thm:rim-SubR-wk-1}{%
\isa{\isaconst{rim{\isacharunderscore}{\kern0pt}SubR}\ {\isacharparenleft}{\kern0pt}{\isasymlambda}\isabound{j}{\isachardot}{\kern0pt}\ \isaconst{gmsV}\ {\isacharparenleft}{\kern0pt}\isaconst{Suc}\ \isabound{j}{\isacharparenright}{\kern0pt}{\isacharparenright}{\kern0pt}\ {\isacharparenleft}{\kern0pt}\isavar{Y}\ {\isacharhash}{\kern0pt}\ \isavar{{\isasymDelta}}{\isacharparenright}{\kern0pt}\ \isavar{{\isasymDelta}}}%
}%
\SNIP{Hybrids-Paper-Statements:thm:rim-adm-Dc-0}{%
\isakeywordONE{thm}\isamarkupfalse%
\ rim{\isacharunderscore}{\kern0pt}adm{\isacharunderscore}{\kern0pt}Dc%
\isanewline%
}%
\SNIP{Hybrids-Paper-Statements:thm:rim-adm-Dc-1}{%
\isa{\isafree{adm}\ \isavar{A}\ {\isasymLongrightarrow}\ \isafree{adm}\ {\isacharparenleft}{\kern0pt}\isaconst{rim{\isacharunderscore}{\kern0pt}Dc}\ {\isacharparenleft}{\kern0pt}\isaconst{gms{\isacharunderscore}{\kern0pt}subT}\ \isavar{{\isasymtau}}\ \isavar{A}{\isacharparenright}{\kern0pt}{\isacharparenright}{\kern0pt}}%
}%
\SNIP{Hybrids-Paper-Statements:thm:rim-ctx3-L-0}{%
\isakeywordONE{thm}\isamarkupfalse%
\ rim{\isacharunderscore}{\kern0pt}ctx{\isadigit{3}}{\isacharunderscore}{\kern0pt}L%
\isanewline%
}%
\SNIP{Hybrids-Paper-Statements:thm:rim-ctx3-L-1}{%
\isa{\isavar{{\isasymGamma}}\ {\isasymturnstile}\ \isavar{{\isasymphi}}\ {\isasymLongrightarrow}\ \isactrlbold v\isactrlsub {\isadigit{0}}\ \isactrlbold N\ {\isasymtriangleright}\ {\isasymupharpoonleft}{\isacharparenleft}{\kern0pt}\isactrlbold v\isactrlsub {\isadigit{0}}\ \isactrlbold N\ {\isasymtriangleright}\ {\isasymupharpoonleft}{\isacharparenleft}{\kern0pt}\isactrlbold v\isactrlsub {\isadigit{0}}\ \isactrlbold N\ {\isasymtriangleright}\ {\isasymupharpoonleft}\isavar{{\isasymGamma}}{\isacharparenright}{\kern0pt}{\isacharparenright}{\kern0pt}\ {\isasymturnstile}\ \isaconst{lift}\ {\isadigit{0}}\ {\isadigit{3}}\ \isavar{{\isasymphi}}}%
}%
\SNIP{Hybrids-Paper-Statements:thm:rim-ctx3-v-0}{%
\isakeywordONE{thm}\isamarkupfalse%
\ rim{\isacharunderscore}{\kern0pt}ctx{\isadigit{3}}{\isacharunderscore}{\kern0pt}v%
\isanewline%
}%
\SNIP{Hybrids-Paper-Statements:thm:rim-ctx3-v-1}{%
\isa{\isactrlbold v\isactrlsub {\isadigit{0}}\ \isactrlbold N\ {\isasymtriangleright}\ {\isasymupharpoonleft}{\isacharparenleft}{\kern0pt}\isactrlbold v\isactrlsub {\isadigit{0}}\ \isactrlbold N\ {\isasymtriangleright}\ {\isasymupharpoonleft}{\isacharparenleft}{\kern0pt}\isactrlbold v\isactrlsub {\isadigit{0}}\ \isactrlbold N\ {\isasymtriangleright}\ {\isasymupharpoonleft}\isavar{{\isasymGamma}}{\isacharparenright}{\kern0pt}{\isacharparenright}{\kern0pt}\ {\isasymturnstile}\ \isactrlbold v\isactrlsub {\isadigit{0}}\ \isactrlbold N\isasep\isanewline%
}%
\SNIP{Hybrids-Paper-Statements:thm:rim-ctx3-v-2}{%
\isactrlbold v\isactrlsub {\isadigit{0}}\ \isactrlbold N\ {\isasymtriangleright}\ {\isasymupharpoonleft}{\isacharparenleft}{\kern0pt}\isactrlbold v\isactrlsub {\isadigit{0}}\ \isactrlbold N\ {\isasymtriangleright}\ {\isasymupharpoonleft}{\isacharparenleft}{\kern0pt}\isactrlbold v\isactrlsub {\isadigit{0}}\ \isactrlbold N\ {\isasymtriangleright}\ {\isasymupharpoonleft}\isavar{{\isasymGamma}}{\isacharparenright}{\kern0pt}{\isacharparenright}{\kern0pt}\ {\isasymturnstile}\ \isaconst{trmVar}\ {\isadigit{1}}\ \isactrlbold N\isasep\isanewline%
}%
\SNIP{Hybrids-Paper-Statements:thm:rim-ctx3-v-3}{%
\isactrlbold v\isactrlsub {\isadigit{0}}\ \isactrlbold N\ {\isasymtriangleright}\ {\isasymupharpoonleft}{\isacharparenleft}{\kern0pt}\isactrlbold v\isactrlsub {\isadigit{0}}\ \isactrlbold N\ {\isasymtriangleright}\ {\isasymupharpoonleft}{\isacharparenleft}{\kern0pt}\isactrlbold v\isactrlsub {\isadigit{0}}\ \isactrlbold N\ {\isasymtriangleright}\ {\isasymupharpoonleft}\isavar{{\isasymGamma}}{\isacharparenright}{\kern0pt}{\isacharparenright}{\kern0pt}\ {\isasymturnstile}\ \isaconst{trmVar}\ {\isadigit{2}}\ \isactrlbold N}%
}%
\SNIP{Hybrids-Paper-Statements:thm:rim-fin0-E-0}{%
\isakeywordONE{thm}\isamarkupfalse%
\ rim{\isacharunderscore}{\kern0pt}fin{\isadigit{0}}{\isacharunderscore}{\kern0pt}E%
\isanewline%
}%
\SNIP{Hybrids-Paper-Statements:thm:rim-fin0-E-1}{%
\isa{{\isasymlbrakk}\isavar{{\isasymTheta}}\ {\isasymturnstile}\ \isaconst{rim{\isacharunderscore}{\kern0pt}per}\ \isafree{imp}\ {\isacharparenleft}{\kern0pt}\isaconst{gmsFin}\ {\isadigit{0}}{\isacharparenright}{\kern0pt}\ \isavar{{\isasymtau}}\ \isavar{{\isasymrho}}\ \isavar{z}\ \isavar{z{\isacharprime}{\kern0pt}}{\isacharsemicolon}{\kern0pt}\ \isavar{{\isasymTheta}}\ {\isasymturnstile}\ \isavar{z}\ \isactrlbold N{\isacharsemicolon}{\kern0pt}\ \isavar{{\isasymTheta}}\ {\isasymturnstile}\ \isavar{z{\isacharprime}{\kern0pt}}\ \isactrlbold N{\isacharsemicolon}{\kern0pt}\ \isafree{W}\ \isavar{c}{\isasymrbrakk}\ {\isasymLongrightarrow}\ \isavar{{\isasymTheta}}\ {\isasymturnstile}\ \isavar{c}}%
}%
\SNIP{Hybrids-Paper-Statements:thm:rim-fin-cases-0}{%
\isakeywordONE{thm}\isamarkupfalse%
\ rim{\isacharunderscore}{\kern0pt}fin{\isacharunderscore}{\kern0pt}cases%
\isanewline%
}%
\SNIP{Hybrids-Paper-Statements:thm:rim-fin-cases-1}{%
\isa{{\isasymlbrakk}\isavar{{\isasymTheta}}\ {\isasymturnstile}\ \isavar{v}\ \isactrlbold N{\isacharsemicolon}{\kern0pt}\ \isavar{{\isasymTheta}}\ {\isasymturnstile}\ \isaconst{rga{\isachardot}{\kern0pt}gapSub}\ {\isacharparenleft}{\kern0pt}\isactrlbold S\ \isavar{v}{\isacharparenright}{\kern0pt}\ {\isacharparenleft}{\kern0pt}\isactrlbold n\isavar{n}{\isacharparenright}{\kern0pt}\ \isactrlbold {\isacharequal}{\kern0pt}\ \isactrlbold {\isadigit{0}}{\isacharsemicolon}{\kern0pt}\ \isafree{W}\ \isavar{c}{\isacharsemicolon}{\kern0pt}\ {\isasymAnd}\isabound{m}\ \isabound{{\isasymTheta}{\isacharprime}{\kern0pt}}{\isachardot}{\kern0pt}\ {\isasymlbrakk}\isabound{m}\ {\isacharless}{\kern0pt}\ \isavar{n}{\isacharsemicolon}{\kern0pt}\ {\isasymAnd}\isabound{{\isasymphi}}{\isachardot}{\kern0pt}\ \isavar{{\isasymTheta}}\ {\isasymturnstile}\ \isabound{{\isasymphi}}\ {\isasymLongrightarrow}\ \isabound{{\isasymTheta}{\isacharprime}{\kern0pt}}\ {\isasymturnstile}\ \isabound{{\isasymphi}}{\isacharsemicolon}{\kern0pt}\ \isabound{{\isasymTheta}{\isacharprime}{\kern0pt}}\ {\isasymturnstile}\ \isavar{v}\ \isactrlbold {\isacharequal}{\kern0pt}\ \isactrlbold n\isabound{m}{\isasymrbrakk}\ {\isasymLongrightarrow}\ \isabound{{\isasymTheta}{\isacharprime}{\kern0pt}}\ {\isasymturnstile}\ \isavar{c}{\isasymrbrakk}\ {\isasymLongrightarrow}\ \isavar{{\isasymTheta}}\ {\isasymturnstile}\ \isavar{c}}%
}%
\SNIP{Hybrids-Paper-Statements:thm:rim-soundG-0}{%
\isakeywordONE{thm}\isamarkupfalse%
\ rim{\isacharunderscore}{\kern0pt}soundG%
\isanewline%
}%
\SNIP{Hybrids-Paper-Statements:thm:rim-soundG-1}{%
\isa{{\isasymlbrakk}{\isasymAnd}\isabound{A}{\isachardot}{\kern0pt}\ \isavar{jA}\ \isabound{A}\ {\isasymLongrightarrow}\ \isafree{adm}\ {\isacharparenleft}{\kern0pt}\isaconst{gms{\isacharunderscore}{\kern0pt}erT}\ \isabound{A}{\isacharparenright}{\kern0pt}{\isacharsemicolon}{\kern0pt}\ \isaconst{gml{\isacharunderscore}{\kern0pt}derGF}\ \isavar{jA}\ \isavar{n}\ \isavar{J}{\isacharsemicolon}{\kern0pt}\ \isaconst{gmk{\isacharunderscore}{\kern0pt}vctxGF}\ \isavar{jA}\ \isavar{n}\ {\isacharparenleft}{\kern0pt}\isaconst{gms{\isacharunderscore}{\kern0pt}gml{\isacharunderscore}{\kern0pt}ctx}\ \isavar{J}{\isacharparenright}{\kern0pt}{\isasymrbrakk}\ {\isasymLongrightarrow}\ \isaconst{rim{\isacharunderscore}{\kern0pt}holds}\ \isavar{J}}%
}%
\SNIP{Hybrids-Paper-Statements:thm:rim-lk-N-0}{%
\isakeywordONE{thm}\isamarkupfalse%
\ rim{\isacharunderscore}{\kern0pt}lk{\isacharunderscore}{\kern0pt}N%
\isanewline%
}%
\SNIP{Hybrids-Paper-Statements:thm:rim-lk-N-1}{%
\isa{\isaconst{rim{\isacharunderscore}{\kern0pt}envN}\ \isavar{{\isasymGamma}}\ \isavar{{\isasymrho}}\ {\isasymLongrightarrow}\ \isavar{{\isasymGamma}}\ {\isasymturnstile}\ \isaconst{rga{\isachardot}{\kern0pt}cmLk}\ \isavar{{\isasymrho}}\ \isavar{i}\ \isactrlbold N}%
}%
\SNIP{Hybrids-Paper-Statements:thm:rim-per-ZSuc-0}{%
\isakeywordONE{thm}\isamarkupfalse%
\ rim{\isacharunderscore}{\kern0pt}per{\isacharunderscore}{\kern0pt}ZSuc%
\isanewline%
}%
\SNIP{Hybrids-Paper-Statements:thm:rim-per-ZSuc-1}{%
\isa{\isaconst{rim{\isacharunderscore}{\kern0pt}per}\ \isafree{imp}\ {\isacharparenleft}{\kern0pt}\isaconst{gms{\isacharunderscore}{\kern0pt}subT}\ {\isacharparenleft}{\kern0pt}\isaconst{case{\isacharunderscore}{\kern0pt}nat}\ {\isacharparenleft}{\kern0pt}\isaconst{gmsSuc}\ {\isacharparenleft}{\kern0pt}\isaconst{gmsV}\ {\isacharparenleft}{\kern0pt}\isaconst{Suc}\ {\isadigit{0}}{\isacharparenright}{\kern0pt}{\isacharparenright}{\kern0pt}{\isacharparenright}{\kern0pt}\ {\isacharparenleft}{\kern0pt}{\isasymlambda}\isabound{i}{\isachardot}{\kern0pt}\ \isaconst{gmsV}\ {\isacharparenleft}{\kern0pt}\isaconst{Suc}\ {\isacharparenleft}{\kern0pt}\isaconst{Suc}\ \isabound{i}{\isacharparenright}{\kern0pt}{\isacharparenright}{\kern0pt}{\isacharparenright}{\kern0pt}{\isacharparenright}{\kern0pt}\ \isavar{Zm}{\isacharparenright}{\kern0pt}\ {\isacharparenleft}{\kern0pt}\isaconst{gms{\isacharunderscore}{\kern0pt}upS}\ {\isacharparenleft}{\kern0pt}\isaconst{gms{\isacharunderscore}{\kern0pt}upS}\ \isavar{{\isasymtau}}{\isacharparenright}{\kern0pt}{\isacharparenright}{\kern0pt}\ \isavar{{\isasymrho}{\isadigit{2}}{\isachardot}{\kern0pt}{\isadigit{0}}}\ \isavar{u}\ \isavar{v}\ {\isacharequal}{\kern0pt}\ \isaconst{rim{\isacharunderscore}{\kern0pt}per}\ \isafree{imp}\ \isavar{Zm}\ {\isacharparenleft}{\kern0pt}\isaconst{case{\isacharunderscore}{\kern0pt}nat}\ {\isacharparenleft}{\kern0pt}\isaconst{gmsSuc}\ {\isacharparenleft}{\kern0pt}\isaconst{gmsV}\ {\isacharparenleft}{\kern0pt}\isaconst{Suc}\ {\isadigit{0}}{\isacharparenright}{\kern0pt}{\isacharparenright}{\kern0pt}{\isacharparenright}{\kern0pt}\ {\isacharparenleft}{\kern0pt}{\isasymlambda}\isabound{i}{\isachardot}{\kern0pt}\ \isaconst{gms{\isacharunderscore}{\kern0pt}liftO}\ {\isacharparenleft}{\kern0pt}\isaconst{gms{\isacharunderscore}{\kern0pt}liftO}\ {\isacharparenleft}{\kern0pt}\isavar{{\isasymtau}}\ \isabound{i}{\isacharparenright}{\kern0pt}{\isacharparenright}{\kern0pt}{\isacharparenright}{\kern0pt}{\isacharparenright}{\kern0pt}\ \isavar{{\isasymrho}{\isadigit{2}}{\isachardot}{\kern0pt}{\isadigit{0}}}\ \isavar{u}\ \isavar{v}}%
}%
\SNIP{Hybrids-Paper-Statements:thm:rim-per-inst-0}{%
\isakeywordONE{thm}\isamarkupfalse%
\ rim{\isacharunderscore}{\kern0pt}per{\isacharunderscore}{\kern0pt}inst%
\isanewline%
}%
\SNIP{Hybrids-Paper-Statements:thm:rim-per-inst-1}{%
\isa{\isaconst{rim{\isacharunderscore}{\kern0pt}per}\ \isafree{imp}\ {\isacharparenleft}{\kern0pt}\isaconst{gms{\isacharunderscore}{\kern0pt}subT}\ {\isacharparenleft}{\kern0pt}\isaconst{case{\isacharunderscore}{\kern0pt}nat}\ \isavar{x}\ \isaconst{gmsV}{\isacharparenright}{\kern0pt}\ \isavar{Y}{\isacharparenright}{\kern0pt}\ \isavar{{\isasymtau}}\ \isavar{{\isasymrho}}\ \isavar{z}\ \isavar{z{\isacharprime}{\kern0pt}}\ {\isacharequal}{\kern0pt}\ \isaconst{rim{\isacharunderscore}{\kern0pt}per}\ \isafree{imp}\ \isavar{Y}\ {\isacharparenleft}{\kern0pt}\isaconst{case{\isacharunderscore}{\kern0pt}nat}\ {\isacharparenleft}{\kern0pt}\isaconst{gms{\isacharunderscore}{\kern0pt}subO}\ \isavar{{\isasymtau}}\ \isavar{x}{\isacharparenright}{\kern0pt}\ \isavar{{\isasymtau}}{\isacharparenright}{\kern0pt}\ \isavar{{\isasymrho}}\ \isavar{z}\ \isavar{z{\isacharprime}{\kern0pt}}}%
}%
\SNIP{Hybrids-Paper-Statements:thm:rim-piF-sy-0}{%
\isakeywordONE{thm}\isamarkupfalse%
\ rim{\isacharunderscore}{\kern0pt}piF{\isacharunderscore}{\kern0pt}sy%
\isanewline%
}%
\SNIP{Hybrids-Paper-Statements:thm:rim-piF-sy-1}{%
\isa{{\isasymlbrakk}\isaconst{rim{\isacharunderscore}{\kern0pt}KC}\ \isavar{{\isasymDelta}}{\isacharsemicolon}{\kern0pt}\ \isaconst{rim{\isacharunderscore}{\kern0pt}KTb}\ \isavar{{\isasymDelta}}\ \isavar{X}{\isacharsemicolon}{\kern0pt}\ \isaconst{rim{\isacharunderscore}{\kern0pt}KTb}\ {\isacharparenleft}{\kern0pt}\isavar{X}\ {\isacharhash}{\kern0pt}\ \isavar{{\isasymDelta}}{\isacharparenright}{\kern0pt}\ \isavar{Y}{\isacharsemicolon}{\kern0pt}\ \isafree{adm}\ \isavar{X}{\isacharsemicolon}{\kern0pt}\ \isaconst{rim{\isacharunderscore}{\kern0pt}Rel}\ \isavar{{\isasymTheta}}\ \isavar{{\isasymDelta}}\ \isavar{{\isasymtau}}\ \isavar{{\isasymrho}}\ \isavar{{\isasymtau}}\ \isavar{{\isasymrho}}{\isacharsemicolon}{\kern0pt}\ \isavar{{\isasymTheta}}\ {\isasymturnstile}\ \isavar{z}\ \isactrlbold N{\isacharsemicolon}{\kern0pt}\ \isavar{{\isasymTheta}}\ {\isasymturnstile}\ \isavar{z{\isacharprime}{\kern0pt}}\ \isactrlbold N{\isacharsemicolon}{\kern0pt}\ \isavar{{\isasymTheta}}\ {\isasymturnstile}\ \isaconst{rim{\isacharunderscore}{\kern0pt}per}\ \isafree{imp}\ {\isacharparenleft}{\kern0pt}\isaconst{gmsPi}\ \isavar{X}\ \isavar{Y}{\isacharparenright}{\kern0pt}\ \isavar{{\isasymtau}}\ \isavar{{\isasymrho}}\ \isavar{z}\ \isavar{z{\isacharprime}{\kern0pt}}{\isasymrbrakk}\ {\isasymLongrightarrow}\ \isavar{{\isasymTheta}}\ {\isasymturnstile}\ \isaconst{rim{\isacharunderscore}{\kern0pt}per}\ \isafree{imp}\ {\isacharparenleft}{\kern0pt}\isaconst{gmsPi}\ \isavar{X}\ \isavar{Y}{\isacharparenright}{\kern0pt}\ \isavar{{\isasymtau}}\ \isavar{{\isasymrho}}\ \isavar{z{\isacharprime}{\kern0pt}}\ \isavar{z}}%
}%
\SNIP{Hybrids-Paper-Statements:thm:rim-piF-tr-0}{%
\isakeywordONE{thm}\isamarkupfalse%
\ rim{\isacharunderscore}{\kern0pt}piF{\isacharunderscore}{\kern0pt}tr%
\isanewline%
}%
\SNIP{Hybrids-Paper-Statements:thm:rim-piF-tr-1}{%
\isa{{\isasymlbrakk}\isaconst{rim{\isacharunderscore}{\kern0pt}KC}\ \isavar{{\isasymDelta}}{\isacharsemicolon}{\kern0pt}\ \isaconst{rim{\isacharunderscore}{\kern0pt}KTb}\ \isavar{{\isasymDelta}}\ \isavar{X}{\isacharsemicolon}{\kern0pt}\ \isaconst{rim{\isacharunderscore}{\kern0pt}KTb}\ {\isacharparenleft}{\kern0pt}\isavar{X}\ {\isacharhash}{\kern0pt}\ \isavar{{\isasymDelta}}{\isacharparenright}{\kern0pt}\ \isavar{Y}{\isacharsemicolon}{\kern0pt}\ \isafree{adm}\ \isavar{X}{\isacharsemicolon}{\kern0pt}\ \isaconst{rim{\isacharunderscore}{\kern0pt}Rel}\ \isavar{{\isasymTheta}}\ \isavar{{\isasymDelta}}\ \isavar{{\isasymtau}}\ \isavar{{\isasymrho}}\ \isavar{{\isasymtau}{\isacharprime}{\kern0pt}}\ \isavar{{\isasymrho}{\isacharprime}{\kern0pt}}{\isacharsemicolon}{\kern0pt}\ \isavar{{\isasymTheta}}\ {\isasymturnstile}\ \isavar{z}\ \isactrlbold N{\isacharsemicolon}{\kern0pt}\ \isavar{{\isasymTheta}}\ {\isasymturnstile}\ \isavar{z{\isacharprime}{\kern0pt}}\ \isactrlbold N{\isacharsemicolon}{\kern0pt}\ \isavar{{\isasymTheta}}\ {\isasymturnstile}\ \isaconst{rim{\isacharunderscore}{\kern0pt}per}\ \isafree{imp}\ {\isacharparenleft}{\kern0pt}\isaconst{gmsPi}\ \isavar{X}\ \isavar{Y}{\isacharparenright}{\kern0pt}\ \isavar{{\isasymtau}}\ \isavar{{\isasymrho}}\ \isavar{z}\ \isavar{z{\isacharprime}{\kern0pt}}{\isasymrbrakk}\ {\isasymLongrightarrow}\ \isavar{{\isasymTheta}}\ {\isasymturnstile}\ \isaconst{rim{\isacharunderscore}{\kern0pt}per}\ \isafree{imp}\ {\isacharparenleft}{\kern0pt}\isaconst{gmsPi}\ \isavar{X}\ \isavar{Y}{\isacharparenright}{\kern0pt}\ \isavar{{\isasymtau}{\isacharprime}{\kern0pt}}\ \isavar{{\isasymrho}{\isacharprime}{\kern0pt}}\ \isavar{z}\ \isavar{z{\isacharprime}{\kern0pt}}}%
}%
\SNIP{Hybrids-Paper-Statements:thm:rim-piF-tt-0}{%
\isakeywordONE{thm}\isamarkupfalse%
\ rim{\isacharunderscore}{\kern0pt}piF{\isacharunderscore}{\kern0pt}tt%
\isanewline%
}%
\SNIP{Hybrids-Paper-Statements:thm:rim-piF-tt-1}{%
\isa{{\isasymlbrakk}\isaconst{rim{\isacharunderscore}{\kern0pt}KC}\ \isavar{{\isasymDelta}}{\isacharsemicolon}{\kern0pt}\ \isaconst{rim{\isacharunderscore}{\kern0pt}KTb}\ \isavar{{\isasymDelta}}\ \isavar{X}{\isacharsemicolon}{\kern0pt}\ \isaconst{rim{\isacharunderscore}{\kern0pt}KTb}\ {\isacharparenleft}{\kern0pt}\isavar{X}\ {\isacharhash}{\kern0pt}\ \isavar{{\isasymDelta}}{\isacharparenright}{\kern0pt}\ \isavar{Y}{\isacharsemicolon}{\kern0pt}\ \isafree{adm}\ \isavar{X}{\isacharsemicolon}{\kern0pt}\ \isaconst{rim{\isacharunderscore}{\kern0pt}Rel}\ \isavar{{\isasymTheta}}\ \isavar{{\isasymDelta}}\ \isavar{{\isasymtau}}\ \isavar{{\isasymrho}}\ \isavar{{\isasymtau}}\ \isavar{{\isasymrho}}{\isacharsemicolon}{\kern0pt}\ \isavar{{\isasymTheta}}\ {\isasymturnstile}\ \isavar{z}\ \isactrlbold N{\isacharsemicolon}{\kern0pt}\ \isavar{{\isasymTheta}}\ {\isasymturnstile}\ \isavar{z{\isacharprime}{\kern0pt}}\ \isactrlbold N{\isacharsemicolon}{\kern0pt}\ \isavar{{\isasymTheta}}\ {\isasymturnstile}\ \isavar{z{\isacharprime}{\kern0pt}{\isacharprime}{\kern0pt}}\ \isactrlbold N{\isacharsemicolon}{\kern0pt}\ \isavar{{\isasymTheta}}\ {\isasymturnstile}\ \isaconst{rim{\isacharunderscore}{\kern0pt}per}\ \isafree{imp}\ {\isacharparenleft}{\kern0pt}\isaconst{gmsPi}\ \isavar{X}\ \isavar{Y}{\isacharparenright}{\kern0pt}\ \isavar{{\isasymtau}}\ \isavar{{\isasymrho}}\ \isavar{z}\ \isavar{z{\isacharprime}{\kern0pt}}{\isacharsemicolon}{\kern0pt}\ \isavar{{\isasymTheta}}\ {\isasymturnstile}\ \isaconst{rim{\isacharunderscore}{\kern0pt}per}\ \isafree{imp}\ {\isacharparenleft}{\kern0pt}\isaconst{gmsPi}\ \isavar{X}\ \isavar{Y}{\isacharparenright}{\kern0pt}\ \isavar{{\isasymtau}}\ \isavar{{\isasymrho}}\ \isavar{z{\isacharprime}{\kern0pt}}\ \isavar{z{\isacharprime}{\kern0pt}{\isacharprime}{\kern0pt}}{\isasymrbrakk}\ {\isasymLongrightarrow}\ \isavar{{\isasymTheta}}\ {\isasymturnstile}\ \isaconst{rim{\isacharunderscore}{\kern0pt}per}\ \isafree{imp}\ {\isacharparenleft}{\kern0pt}\isaconst{gmsPi}\ \isavar{X}\ \isavar{Y}{\isacharparenright}{\kern0pt}\ \isavar{{\isasymtau}}\ \isavar{{\isasymrho}}\ \isavar{z}\ \isavar{z{\isacharprime}{\kern0pt}{\isacharprime}{\kern0pt}}}%
}%
\SNIP{Hybrids-Paper-Statements:thm:rim-pi-E-0}{%
\isakeywordONE{thm}\isamarkupfalse%
\ rim{\isacharunderscore}{\kern0pt}pi{\isacharunderscore}{\kern0pt}E%
\isanewline%
}%
\SNIP{Hybrids-Paper-Statements:thm:rim-pi-E-1}{%
\isa{{\isasymlbrakk}\isavar{{\isasymTheta}}\ {\isasymturnstile}\ \isaconst{rim{\isacharunderscore}{\kern0pt}per}\ \isafree{imp}\ {\isacharparenleft}{\kern0pt}\isaconst{gmsPi}\ \isavar{A}\ \isavar{B}{\isacharparenright}{\kern0pt}\ \isavar{{\isasymtau}}\ \isavar{{\isasymrho}}\ \isavar{z}\ \isavar{z{\isacharprime}{\kern0pt}}{\isacharsemicolon}{\kern0pt}\ \isavar{{\isasymTheta}}\ {\isasymturnstile}\ \isaconst{rim{\isacharunderscore}{\kern0pt}per}\ \isafree{imp}\ \isavar{A}\ \isavar{{\isasymtau}}\ \isavar{{\isasymrho}}\ \isavar{x}\ \isavar{x{\isacharprime}{\kern0pt}}{\isacharsemicolon}{\kern0pt}\ \isaconst{rim{\isacharunderscore}{\kern0pt}envN}\ \isavar{{\isasymTheta}}\ \isavar{{\isasymrho}}{\isacharsemicolon}{\kern0pt}\ \isavar{{\isasymTheta}}\ {\isasymturnstile}\ \isavar{x}\ \isactrlbold N{\isacharsemicolon}{\kern0pt}\ \isavar{{\isasymTheta}}\ {\isasymturnstile}\ \isavar{x{\isacharprime}{\kern0pt}}\ \isactrlbold N{\isacharsemicolon}{\kern0pt}\ \isavar{{\isasymTheta}}\ {\isasymturnstile}\ \isavar{z}\ \isactrlbold N{\isacharsemicolon}{\kern0pt}\ \isavar{{\isasymTheta}}\ {\isasymturnstile}\ \isavar{z{\isacharprime}{\kern0pt}}\ \isactrlbold N{\isasymrbrakk}\ {\isasymLongrightarrow}\ \isavar{{\isasymTheta}}\ {\isasymturnstile}\ \isaconst{rim{\isacharunderscore}{\kern0pt}per}\ \isafree{imp}\ \isavar{B}\ {\isacharparenleft}{\kern0pt}\isaconst{gms{\isacharunderscore}{\kern0pt}upS}\ \isavar{{\isasymtau}}{\isacharparenright}{\kern0pt}\ {\isacharparenleft}{\kern0pt}\isavar{x}\ {\isacharhash}{\kern0pt}\ \isavar{{\isasymrho}}{\isacharparenright}{\kern0pt}\ {\isacharparenleft}{\kern0pt}\isaconst{rga{\isachardot}{\kern0pt}cmApp}\ \isavar{z}\ \isavar{x}{\isacharparenright}{\kern0pt}\ {\isacharparenleft}{\kern0pt}\isaconst{rga{\isachardot}{\kern0pt}cmApp}\ \isavar{z{\isacharprime}{\kern0pt}}\ \isavar{x{\isacharprime}{\kern0pt}}{\isacharparenright}{\kern0pt}}%
}%
\SNIP{Hybrids-Paper-Statements:thm:rim-pi-I-0}{%
\isakeywordONE{thm}\isamarkupfalse%
\ rim{\isacharunderscore}{\kern0pt}pi{\isacharunderscore}{\kern0pt}I%
\isanewline%
}%
\SNIP{Hybrids-Paper-Statements:thm:rim-pi-I-1}{%
\isa{{\isasymlbrakk}\isafree{adm}\ \isavar{A}{\isacharsemicolon}{\kern0pt}\ \isaconst{rim{\isacharunderscore}{\kern0pt}envN}\ \isavar{{\isasymTheta}}\ \isavar{{\isasymrho}}{\isacharsemicolon}{\kern0pt}\ \isaconst{rim{\isacharunderscore}{\kern0pt}hyp}\ \isafree{imp}\ \isavar{A}\ \isavar{{\isasymtau}}\ {\isacharparenleft}{\kern0pt}\isaconst{map}\ {\isacharparenleft}{\kern0pt}\isaconst{lift}\ {\isadigit{0}}\ {\isadigit{3}}{\isacharparenright}{\kern0pt}\ \isavar{{\isasymrho}}{\isacharparenright}{\kern0pt}\ {\isacharparenleft}{\kern0pt}\isaconst{trmVar}\ {\isadigit{2}}{\isacharparenright}{\kern0pt}\ {\isacharparenleft}{\kern0pt}\isaconst{trmVar}\ {\isadigit{1}}{\isacharparenright}{\kern0pt}\ \isactrlbold v\isactrlsub {\isadigit{0}}\ {\isasymtriangleright}\ \isactrlbold v\isactrlsub {\isadigit{0}}\ \isactrlbold N\ {\isasymtriangleright}\ {\isasymupharpoonleft}{\isacharparenleft}{\kern0pt}\isactrlbold v\isactrlsub {\isadigit{0}}\ \isactrlbold N\ {\isasymtriangleright}\ {\isasymupharpoonleft}{\isacharparenleft}{\kern0pt}\isactrlbold v\isactrlsub {\isadigit{0}}\ \isactrlbold N\ {\isasymtriangleright}\ {\isasymupharpoonleft}\isavar{{\isasymTheta}}{\isacharparenright}{\kern0pt}{\isacharparenright}{\kern0pt}\ {\isasymturnstile}\ \isaconst{rim{\isacharunderscore}{\kern0pt}per}\ \isafree{imp}\ \isavar{B}\ {\isacharparenleft}{\kern0pt}\isaconst{gms{\isacharunderscore}{\kern0pt}upS}\ \isavar{{\isasymtau}}{\isacharparenright}{\kern0pt}\ {\isacharparenleft}{\kern0pt}\isaconst{trmVar}\ {\isadigit{2}}\ {\isacharhash}{\kern0pt}\ \isaconst{map}\ {\isacharparenleft}{\kern0pt}\isaconst{lift}\ {\isadigit{0}}\ {\isadigit{3}}{\isacharparenright}{\kern0pt}\ \isavar{{\isasymrho}}{\isacharparenright}{\kern0pt}\ {\isacharparenleft}{\kern0pt}\isaconst{rga{\isachardot}{\kern0pt}cmApp}\ {\isacharparenleft}{\kern0pt}\isaconst{lift}\ {\isadigit{0}}\ {\isadigit{3}}\ \isavar{z}{\isacharparenright}{\kern0pt}\ {\isacharparenleft}{\kern0pt}\isaconst{trmVar}\ {\isadigit{2}}{\isacharparenright}{\kern0pt}{\isacharparenright}{\kern0pt}\ {\isacharparenleft}{\kern0pt}\isaconst{rga{\isachardot}{\kern0pt}cmApp}\ {\isacharparenleft}{\kern0pt}\isaconst{lift}\ {\isadigit{0}}\ {\isadigit{3}}\ \isavar{z{\isacharprime}{\kern0pt}}{\isacharparenright}{\kern0pt}\ {\isacharparenleft}{\kern0pt}\isaconst{trmVar}\ {\isadigit{1}}{\isacharparenright}{\kern0pt}{\isacharparenright}{\kern0pt}{\isasymrbrakk}\ {\isasymLongrightarrow}\ \isavar{{\isasymTheta}}\ {\isasymturnstile}\ \isaconst{rim{\isacharunderscore}{\kern0pt}per}\ \isafree{imp}\ {\isacharparenleft}{\kern0pt}\isaconst{gmsPi}\ \isavar{A}\ \isavar{B}{\isacharparenright}{\kern0pt}\ \isavar{{\isasymtau}}\ \isavar{{\isasymrho}}\ \isavar{z}\ \isavar{z{\isacharprime}{\kern0pt}}}%
}%
\SNIP{Hybrids-Paper-Statements:thm:rim-pi-app-0}{%
\isakeywordONE{thm}\isamarkupfalse%
\ rim{\isacharunderscore}{\kern0pt}pi{\isacharunderscore}{\kern0pt}app%
\isanewline%
}%
\SNIP{Hybrids-Paper-Statements:thm:rim-pi-app-1}{%
\isa{{\isasymlbrakk}\isavar{{\isasymTheta}}\ {\isasymturnstile}\ \isaconst{rim{\isacharunderscore}{\kern0pt}per}\ \isafree{imp}\ {\isacharparenleft}{\kern0pt}\isaconst{gmsPi}\ \isavar{A}\ \isavar{B}{\isacharparenright}{\kern0pt}\ \isavar{{\isasymtau}}\ \isavar{{\isasymrho}}\ \isavar{z}\ \isavar{z{\isacharprime}{\kern0pt}}{\isacharsemicolon}{\kern0pt}\ \isavar{{\isasymTheta}}\ {\isasymturnstile}\ \isaconst{rim{\isacharunderscore}{\kern0pt}hyp}\ \isafree{imp}\ \isavar{A}\ \isavar{{\isasymtau}}\ \isavar{{\isasymrho}}\ \isavar{x}\ \isavar{x{\isacharprime}{\kern0pt}}\ \isavar{w}{\isacharsemicolon}{\kern0pt}\ \isaconst{rim{\isacharunderscore}{\kern0pt}envN}\ \isavar{{\isasymTheta}}\ \isavar{{\isasymrho}}{\isacharsemicolon}{\kern0pt}\ \isavar{{\isasymTheta}}\ {\isasymturnstile}\ \isavar{x}\ \isactrlbold N{\isacharsemicolon}{\kern0pt}\ \isavar{{\isasymTheta}}\ {\isasymturnstile}\ \isavar{x{\isacharprime}{\kern0pt}}\ \isactrlbold N{\isacharsemicolon}{\kern0pt}\ \isavar{{\isasymTheta}}\ {\isasymturnstile}\ \isavar{w}\ \isactrlbold N{\isacharsemicolon}{\kern0pt}\ \isavar{{\isasymTheta}}\ {\isasymturnstile}\ \isavar{z}\ \isactrlbold N{\isacharsemicolon}{\kern0pt}\ \isavar{{\isasymTheta}}\ {\isasymturnstile}\ \isavar{z{\isacharprime}{\kern0pt}}\ \isactrlbold N{\isasymrbrakk}\ {\isasymLongrightarrow}\ \isavar{{\isasymTheta}}\ {\isasymturnstile}\ \isaconst{rim{\isacharunderscore}{\kern0pt}per}\ \isafree{imp}\ \isavar{B}\ {\isacharparenleft}{\kern0pt}\isaconst{gms{\isacharunderscore}{\kern0pt}upS}\ \isavar{{\isasymtau}}{\isacharparenright}{\kern0pt}\ {\isacharparenleft}{\kern0pt}\isavar{x}\ {\isacharhash}{\kern0pt}\ \isavar{{\isasymrho}}{\isacharparenright}{\kern0pt}\ {\isacharparenleft}{\kern0pt}\isaconst{rga{\isachardot}{\kern0pt}cmApp}\ \isavar{z}\ \isavar{x}{\isacharparenright}{\kern0pt}\ {\isacharparenleft}{\kern0pt}\isaconst{rga{\isachardot}{\kern0pt}cmApp}\ \isavar{z{\isacharprime}{\kern0pt}}\ \isavar{x{\isacharprime}{\kern0pt}}{\isacharparenright}{\kern0pt}}%
}%
\SNIP{Hybrids-Paper-Statements:thm:rim-pi-inst-0}{%
\isakeywordONE{thm}\isamarkupfalse%
\ rim{\isacharunderscore}{\kern0pt}pi{\isacharunderscore}{\kern0pt}inst%
\isanewline%
}%
\SNIP{Hybrids-Paper-Statements:thm:rim-pi-inst-1}{%
\isa{{\isasymlbrakk}\isavar{{\isasymTheta}}\ {\isasymturnstile}\ \isaconst{rim{\isacharunderscore}{\kern0pt}per}\ \isafree{imp}\ {\isacharparenleft}{\kern0pt}\isaconst{gmsPi}\ \isavar{A}\ \isavar{B}{\isacharparenright}{\kern0pt}\ \isavar{{\isasymtau}}\ \isavar{{\isasymrho}}\ \isavar{z}\ \isavar{z{\isacharprime}{\kern0pt}}{\isacharsemicolon}{\kern0pt}\ \isavar{{\isasymTheta}}\ {\isasymturnstile}\ \isavar{x}\ \isactrlbold N{\isacharsemicolon}{\kern0pt}\ \isavar{{\isasymTheta}}\ {\isasymturnstile}\ \isavar{x{\isacharprime}{\kern0pt}}\ \isactrlbold N{\isacharsemicolon}{\kern0pt}\ \isavar{{\isasymTheta}}\ {\isasymturnstile}\ \isavar{w}\ \isactrlbold N{\isasymrbrakk}\ {\isasymLongrightarrow}\ \isavar{{\isasymTheta}}\ {\isasymturnstile}\ \isaconst{rim{\isacharunderscore}{\kern0pt}piB}\ \isafree{imp}\ \isavar{A}\ \isavar{B}\ \isavar{{\isasymtau}}\ \isavar{{\isasymrho}}\ \isavar{z}\ \isavar{z{\isacharprime}{\kern0pt}}\ \isavar{x}\ \isavar{x{\isacharprime}{\kern0pt}}\ \isavar{w}}%
}%
\SNIP{Hybrids-Paper-Statements:thm:rim-plus-cases-0}{%
\isakeywordONE{thm}\isamarkupfalse%
\ rim{\isacharunderscore}{\kern0pt}plus{\isacharunderscore}{\kern0pt}cases%
\isanewline%
}%
\SNIP{Hybrids-Paper-Statements:thm:rim-plus-cases-1}{%
\isa{{\isasymlbrakk}\isavar{{\isasymTheta}}\ {\isasymturnstile}\ \isaconst{rim{\isacharunderscore}{\kern0pt}per}\ \isafree{imp}\ {\isacharparenleft}{\kern0pt}\isaconst{gmsPlus}\ \isavar{A}\ \isavar{B}{\isacharparenright}{\kern0pt}\ \isavar{{\isasymtau}}\ \isavar{{\isasymrho}}\ \isavar{z}\ \isavar{z{\isacharprime}{\kern0pt}}{\isacharsemicolon}{\kern0pt}\ \isaconst{rim{\isacharunderscore}{\kern0pt}envN}\ \isavar{{\isasymTheta}}\ \isavar{{\isasymrho}}{\isacharsemicolon}{\kern0pt}\ \isavar{{\isasymTheta}}\ {\isasymturnstile}\ \isavar{z}\ \isactrlbold N{\isacharsemicolon}{\kern0pt}\ \isavar{{\isasymTheta}}\ {\isasymturnstile}\ \isavar{z{\isacharprime}{\kern0pt}}\ \isactrlbold N{\isacharsemicolon}{\kern0pt}\ {\isasymAnd}\isabound{{\isasymTheta}{\isacharprime}{\kern0pt}}{\isachardot}{\kern0pt}\ {\isasymlbrakk}{\isasymAnd}\isabound{{\isasymphi}}{\isachardot}{\kern0pt}\ \isavar{{\isasymTheta}}\ {\isasymturnstile}\ \isabound{{\isasymphi}}\ {\isasymLongrightarrow}\ \isabound{{\isasymTheta}{\isacharprime}{\kern0pt}}\ {\isasymturnstile}\ \isabound{{\isasymphi}}{\isacharsemicolon}{\kern0pt}\ \isabound{{\isasymTheta}{\isacharprime}{\kern0pt}}\ {\isasymturnstile}\ \isaconst{rim{\isacharunderscore}{\kern0pt}plB}\ \isactrlbold {\isadigit{0}}\ \isavar{A}\ \isavar{{\isasymtau}}\ \isavar{{\isasymrho}}\ \isavar{z}\ \isavar{z{\isacharprime}{\kern0pt}}{\isasymrbrakk}\ {\isasymLongrightarrow}\ \isabound{{\isasymTheta}{\isacharprime}{\kern0pt}}\ {\isasymturnstile}\ \isavar{c}{\isacharsemicolon}{\kern0pt}\ {\isasymAnd}\isabound{{\isasymTheta}{\isacharprime}{\kern0pt}}{\isachardot}{\kern0pt}\ {\isasymlbrakk}{\isasymAnd}\isabound{{\isasymphi}}{\isachardot}{\kern0pt}\ \isavar{{\isasymTheta}}\ {\isasymturnstile}\ \isabound{{\isasymphi}}\ {\isasymLongrightarrow}\ \isabound{{\isasymTheta}{\isacharprime}{\kern0pt}}\ {\isasymturnstile}\ \isabound{{\isasymphi}}{\isacharsemicolon}{\kern0pt}\ \isabound{{\isasymTheta}{\isacharprime}{\kern0pt}}\ {\isasymturnstile}\ \isaconst{rim{\isacharunderscore}{\kern0pt}plB}\ {\isacharparenleft}{\kern0pt}\isactrlbold S\ \isactrlbold {\isadigit{0}}{\isacharparenright}{\kern0pt}\ \isavar{B}\ \isavar{{\isasymtau}}\ \isavar{{\isasymrho}}\ \isavar{z}\ \isavar{z{\isacharprime}{\kern0pt}}{\isasymrbrakk}\ {\isasymLongrightarrow}\ \isabound{{\isasymTheta}{\isacharprime}{\kern0pt}}\ {\isasymturnstile}\ \isavar{c}{\isasymrbrakk}\ {\isasymLongrightarrow}\ \isavar{{\isasymTheta}}\ {\isasymturnstile}\ \isavar{c}}%
}%
\SNIP{Hybrids-Paper-Statements:thm:rim-psig-holds-0}{%
\isakeywordONE{thm}\isamarkupfalse%
\ rim{\isacharunderscore}{\kern0pt}psig{\isacharunderscore}{\kern0pt}holds%
\isanewline%
}%
\SNIP{Hybrids-Paper-Statements:thm:rim-psig-holds-1}{%
\isa{\isaconst{gms{\isacharunderscore}{\kern0pt}psig}\ \isaconst{rim{\isacharunderscore}{\kern0pt}sC}\ \isaconst{rim{\isacharunderscore}{\kern0pt}sT}\ \isaconst{rim{\isacharunderscore}{\kern0pt}sTE}\ \isaconst{rim{\isacharunderscore}{\kern0pt}sE}\ \isaconst{rim{\isacharunderscore}{\kern0pt}sEE}\ {\isacharparenleft}{\kern0pt}{\isacharhash}{\kern0pt}{\isacharparenright}{\kern0pt}\ {\isacharbrackleft}{\kern0pt}{\isacharbrackright}{\kern0pt}\ \isaconst{gms{\isacharunderscore}{\kern0pt}subT}\ \isaconst{gms{\isacharunderscore}{\kern0pt}subO}\ \isaconst{gmsV}\ \isaconst{gml{\isacharunderscore}{\kern0pt}subT}\ \isaconst{gml{\isacharunderscore}{\kern0pt}subO}\ \isaconst{gmlV}\ \isaconst{gml{\isacharunderscore}{\kern0pt}liftT}\ \isaconst{gml{\isacharunderscore}{\kern0pt}liftO}\ \isaconst{gml{\isacharunderscore}{\kern0pt}instT}\ \isaconst{gml{\isacharunderscore}{\kern0pt}instO}\ \isaconst{gml{\isacharunderscore}{\kern0pt}inst{\isadigit{2}}O}\ \isaconst{gms{\isacharunderscore}{\kern0pt}erT}\ \isaconst{gms{\isacharunderscore}{\kern0pt}erO}}%
}%
\SNIP{Hybrids-Paper-Statements:thm:rim-recP-0}{%
\isakeywordONE{thm}\isamarkupfalse%
\ rim{\isacharunderscore}{\kern0pt}recP%
\isanewline%
}%
\SNIP{Hybrids-Paper-Statements:thm:rim-recP-1}{%
\isa{{\isasymlbrakk}\isaconst{rim{\isacharunderscore}{\kern0pt}KC}\ \isavar{{\isasymDelta}}{\isacharsemicolon}{\kern0pt}\ \isaconst{rim{\isacharunderscore}{\kern0pt}KT}\ {\isacharparenleft}{\kern0pt}\isaconst{gmsNat}\ {\isacharhash}{\kern0pt}\ \isavar{{\isasymDelta}}{\isacharparenright}{\kern0pt}\ \isavar{Zm}{\isacharsemicolon}{\kern0pt}\ \isaconst{rim{\isacharunderscore}{\kern0pt}Rel}\ \isavar{{\isasymTheta}}\ \isavar{{\isasymDelta}}\ \isavar{{\isasymtau}}\ \isavar{{\isasymrho}}\ \isavar{{\isasymtau}{\isacharprime}{\kern0pt}}\ \isavar{{\isasymrho}{\isacharprime}{\kern0pt}}{\isacharsemicolon}{\kern0pt}\ \isaconst{rim{\isacharunderscore}{\kern0pt}sEE}\ \isavar{{\isasymDelta}}\ \isavar{y}\ \isavar{y{\isacharprime}{\kern0pt}}\ {\isacharparenleft}{\kern0pt}\isaconst{gms{\isacharunderscore}{\kern0pt}subT}\ {\isacharparenleft}{\kern0pt}\isaconst{case{\isacharunderscore}{\kern0pt}nat}\ \isaconst{gmsZero}\ \isaconst{gmsV}{\isacharparenright}{\kern0pt}\ \isavar{Zm}{\isacharparenright}{\kern0pt}{\isacharsemicolon}{\kern0pt}\ \isaconst{rim{\isacharunderscore}{\kern0pt}sEE}\ {\isacharparenleft}{\kern0pt}\isavar{Zm}\ {\isacharhash}{\kern0pt}\ \isaconst{gmsNat}\ {\isacharhash}{\kern0pt}\ \isavar{{\isasymDelta}}{\isacharparenright}{\kern0pt}\ \isavar{z}\ \isavar{z{\isacharprime}{\kern0pt}}\ {\isacharparenleft}{\kern0pt}\isaconst{gms{\isacharunderscore}{\kern0pt}subT}\ {\isacharparenleft}{\kern0pt}\isaconst{case{\isacharunderscore}{\kern0pt}nat}\ {\isacharparenleft}{\kern0pt}\isaconst{gmsSuc}\ {\isacharparenleft}{\kern0pt}\isaconst{gmsV}\ {\isacharparenleft}{\kern0pt}\isaconst{Suc}\ {\isadigit{0}}{\isacharparenright}{\kern0pt}{\isacharparenright}{\kern0pt}{\isacharparenright}{\kern0pt}\ {\isacharparenleft}{\kern0pt}{\isasymlambda}\isabound{i}{\isachardot}{\kern0pt}\ \isaconst{gmsV}\ {\isacharparenleft}{\kern0pt}\isaconst{Suc}\ {\isacharparenleft}{\kern0pt}\isaconst{Suc}\ \isabound{i}{\isacharparenright}{\kern0pt}{\isacharparenright}{\kern0pt}{\isacharparenright}{\kern0pt}{\isacharparenright}{\kern0pt}\ \isavar{Zm}{\isacharparenright}{\kern0pt}{\isacharsemicolon}{\kern0pt}\ \isavar{{\isasymTheta}}\ {\isasymturnstile}\ \isavar{n}\ \isactrlbold N{\isasymrbrakk}\ {\isasymLongrightarrow}\ \isavar{{\isasymTheta}}\ {\isasymturnstile}\ \isaconst{rim{\isacharunderscore}{\kern0pt}per}\ \isafree{imp}\ \isavar{Zm}\ {\isacharparenleft}{\kern0pt}\isaconst{gms{\isacharunderscore}{\kern0pt}upS}\ \isavar{{\isasymtau}}{\isacharparenright}{\kern0pt}\ {\isacharparenleft}{\kern0pt}\isaconst{rga{\isachardot}{\kern0pt}cmNum}\ \isavar{n}\ {\isacharhash}{\kern0pt}\ \isavar{{\isasymrho}}{\isacharparenright}{\kern0pt}\ {\isacharparenleft}{\kern0pt}\isaconst{rga{\isachardot}{\kern0pt}gmkRc}\ {\isacharparenleft}{\kern0pt}\isaconst{rga{\isachardot}{\kern0pt}cmNum}\ \isavar{n}{\isacharparenright}{\kern0pt}\ {\isacharparenleft}{\kern0pt}\isaconst{rga{\isachardot}{\kern0pt}gmkC}\ {\isacharparenleft}{\kern0pt}\isaconst{gms{\isacharunderscore}{\kern0pt}subO}\ \isavar{{\isasymtau}}\ \isavar{y}{\isacharparenright}{\kern0pt}\ \isavar{{\isasymrho}}{\isacharparenright}{\kern0pt}\ {\isacharparenleft}{\kern0pt}\isaconst{rga{\isachardot}{\kern0pt}gmkC}\ {\isacharparenleft}{\kern0pt}\isaconst{gms{\isacharunderscore}{\kern0pt}subO}\ \isavar{{\isasymtau}}\ {\isacharparenleft}{\kern0pt}\isaconst{gmsLam}\ {\isacharparenleft}{\kern0pt}\isaconst{gmsLam}\ \isavar{z}{\isacharparenright}{\kern0pt}{\isacharparenright}{\kern0pt}{\isacharparenright}{\kern0pt}\ \isavar{{\isasymrho}}{\isacharparenright}{\kern0pt}{\isacharparenright}{\kern0pt}\ {\isacharparenleft}{\kern0pt}\isaconst{rga{\isachardot}{\kern0pt}gmkRc}\ {\isacharparenleft}{\kern0pt}\isaconst{rga{\isachardot}{\kern0pt}cmNum}\ \isavar{n}{\isacharparenright}{\kern0pt}\ {\isacharparenleft}{\kern0pt}\isaconst{rga{\isachardot}{\kern0pt}gmkC}\ {\isacharparenleft}{\kern0pt}\isaconst{gms{\isacharunderscore}{\kern0pt}subO}\ \isavar{{\isasymtau}{\isacharprime}{\kern0pt}}\ \isavar{y{\isacharprime}{\kern0pt}}{\isacharparenright}{\kern0pt}\ \isavar{{\isasymrho}{\isacharprime}{\kern0pt}}{\isacharparenright}{\kern0pt}\ {\isacharparenleft}{\kern0pt}\isaconst{rga{\isachardot}{\kern0pt}gmkC}\ {\isacharparenleft}{\kern0pt}\isaconst{gms{\isacharunderscore}{\kern0pt}subO}\ \isavar{{\isasymtau}{\isacharprime}{\kern0pt}}\ {\isacharparenleft}{\kern0pt}\isaconst{gmsLam}\ {\isacharparenleft}{\kern0pt}\isaconst{gmsLam}\ \isavar{z{\isacharprime}{\kern0pt}}{\isacharparenright}{\kern0pt}{\isacharparenright}{\kern0pt}{\isacharparenright}{\kern0pt}\ \isavar{{\isasymrho}{\isacharprime}{\kern0pt}}{\isacharparenright}{\kern0pt}{\isacharparenright}{\kern0pt}}%
}%
\SNIP{Hybrids-Paper-Statements:thm:rim-sE-D-0}{%
\isakeywordONE{thm}\isamarkupfalse%
\ rim{\isacharunderscore}{\kern0pt}sE{\isacharunderscore}{\kern0pt}D%
\isanewline%
}%
\SNIP{Hybrids-Paper-Statements:thm:rim-sE-D-1}{%
\isa{{\isasymlbrakk}\isaconst{rim{\isacharunderscore}{\kern0pt}sE}\ \isavar{{\isasymDelta}}\ \isavar{a}\ \isavar{X}{\isacharsemicolon}{\kern0pt}\ \isaconst{rim{\isacharunderscore}{\kern0pt}Rel}\ \isavar{{\isasymTheta}}\ \isavar{{\isasymDelta}}\ \isavar{{\isasymtau}}\ \isavar{{\isasymrho}}\ \isavar{{\isasymtau}{\isacharprime}{\kern0pt}}\ \isavar{{\isasymrho}{\isacharprime}{\kern0pt}}{\isasymrbrakk}\ {\isasymLongrightarrow}\ \isavar{{\isasymTheta}}\ {\isasymturnstile}\ \isaconst{rim{\isacharunderscore}{\kern0pt}per}\ \isafree{imp}\ \isavar{X}\ \isavar{{\isasymtau}}\ \isavar{{\isasymrho}}\ {\isacharparenleft}{\kern0pt}\isaconst{rga{\isachardot}{\kern0pt}gmkC}\ {\isacharparenleft}{\kern0pt}\isaconst{gms{\isacharunderscore}{\kern0pt}subO}\ \isavar{{\isasymtau}}\ \isavar{a}{\isacharparenright}{\kern0pt}\ \isavar{{\isasymrho}}{\isacharparenright}{\kern0pt}\ {\isacharparenleft}{\kern0pt}\isaconst{rga{\isachardot}{\kern0pt}gmkC}\ {\isacharparenleft}{\kern0pt}\isaconst{gms{\isacharunderscore}{\kern0pt}subO}\ \isavar{{\isasymtau}{\isacharprime}{\kern0pt}}\ \isavar{a}{\isacharparenright}{\kern0pt}\ \isavar{{\isasymrho}{\isacharprime}{\kern0pt}}{\isacharparenright}{\kern0pt}}%
}%
\SNIP{Hybrids-Paper-Statements:thm:rim-sT-wk-0}{%
\isakeywordONE{thm}\isamarkupfalse%
\ rim{\isacharunderscore}{\kern0pt}sT{\isacharunderscore}{\kern0pt}wk%
\isanewline%
}%
\SNIP{Hybrids-Paper-Statements:thm:rim-sT-wk-1}{%
\isa{{\isasymlbrakk}\isaconst{rim{\isacharunderscore}{\kern0pt}sT}\ \isavar{{\isasymDelta}}\ \isavar{X}{\isacharsemicolon}{\kern0pt}\ \isaconst{rim{\isacharunderscore}{\kern0pt}sT}\ \isavar{{\isasymDelta}}\ \isavar{Y}{\isasymrbrakk}\ {\isasymLongrightarrow}\ \isaconst{rim{\isacharunderscore}{\kern0pt}sT}\ {\isacharparenleft}{\kern0pt}\isavar{Y}\ {\isacharhash}{\kern0pt}\ \isavar{{\isasymDelta}}{\isacharparenright}{\kern0pt}\ {\isacharparenleft}{\kern0pt}\isaconst{gms{\isacharunderscore}{\kern0pt}subT}\ {\isacharparenleft}{\kern0pt}{\isasymlambda}\isabound{j}{\isachardot}{\kern0pt}\ \isaconst{gmsV}\ {\isacharparenleft}{\kern0pt}\isaconst{Suc}\ \isabound{j}{\isacharparenright}{\kern0pt}{\isacharparenright}{\kern0pt}\ \isavar{X}{\isacharparenright}{\kern0pt}}%
}%
\SNIP{Hybrids-Paper-Statements:thm:rim-s-appE-0}{%
\isakeywordONE{thm}\isamarkupfalse%
\ rim{\isacharunderscore}{\kern0pt}s{\isacharunderscore}{\kern0pt}appE%
\isanewline%
}%
\SNIP{Hybrids-Paper-Statements:thm:rim-s-appE-1}{%
\isa{{\isasymlbrakk}\isaconst{rim{\isacharunderscore}{\kern0pt}sE}\ \isavar{{\isasymDelta}}\ \isavar{w}\ {\isacharparenleft}{\kern0pt}\isaconst{gmsPi}\ \isavar{X}\ \isavar{Y}{\isacharparenright}{\kern0pt}{\isacharsemicolon}{\kern0pt}\ \isaconst{rim{\isacharunderscore}{\kern0pt}sE}\ \isavar{{\isasymDelta}}\ \isavar{x}\ \isavar{X}{\isacharsemicolon}{\kern0pt}\ \isaconst{rim{\isacharunderscore}{\kern0pt}sT}\ \isavar{{\isasymDelta}}\ {\isacharparenleft}{\kern0pt}\isaconst{gms{\isacharunderscore}{\kern0pt}subT}\ {\isacharparenleft}{\kern0pt}\isaconst{case{\isacharunderscore}{\kern0pt}nat}\ \isavar{x}\ \isaconst{gmsV}{\isacharparenright}{\kern0pt}\ \isavar{Y}{\isacharparenright}{\kern0pt}{\isasymrbrakk}\ {\isasymLongrightarrow}\ \isaconst{rim{\isacharunderscore}{\kern0pt}sE}\ \isavar{{\isasymDelta}}\ {\isacharparenleft}{\kern0pt}\isaconst{gmsApp}\ \isavar{w}\ \isavar{x}{\isacharparenright}{\kern0pt}\ {\isacharparenleft}{\kern0pt}\isaconst{gms{\isacharunderscore}{\kern0pt}subT}\ {\isacharparenleft}{\kern0pt}\isaconst{case{\isacharunderscore}{\kern0pt}nat}\ \isavar{x}\ \isaconst{gmsV}{\isacharparenright}{\kern0pt}\ \isavar{Y}{\isacharparenright}{\kern0pt}}%
}%
\SNIP{Hybrids-Paper-Statements:thm:rim-s-appEq-0}{%
\isakeywordONE{thm}\isamarkupfalse%
\ rim{\isacharunderscore}{\kern0pt}s{\isacharunderscore}{\kern0pt}appEq%
\isanewline%
}%
\SNIP{Hybrids-Paper-Statements:thm:rim-s-appEq-1}{%
\isa{{\isasymlbrakk}\isaconst{rim{\isacharunderscore}{\kern0pt}sEE}\ \isavar{{\isasymDelta}}\ \isavar{w}\ \isavar{w{\isacharprime}{\kern0pt}}\ {\isacharparenleft}{\kern0pt}\isaconst{gmsPi}\ \isavar{X}\ \isavar{Y}{\isacharparenright}{\kern0pt}{\isacharsemicolon}{\kern0pt}\ \isaconst{rim{\isacharunderscore}{\kern0pt}sEE}\ \isavar{{\isasymDelta}}\ \isavar{x}\ \isavar{x{\isacharprime}{\kern0pt}}\ \isavar{X}{\isacharsemicolon}{\kern0pt}\ \isaconst{rim{\isacharunderscore}{\kern0pt}sT}\ \isavar{{\isasymDelta}}\ {\isacharparenleft}{\kern0pt}\isaconst{gms{\isacharunderscore}{\kern0pt}subT}\ {\isacharparenleft}{\kern0pt}\isaconst{case{\isacharunderscore}{\kern0pt}nat}\ \isavar{x}\ \isaconst{gmsV}{\isacharparenright}{\kern0pt}\ \isavar{Y}{\isacharparenright}{\kern0pt}{\isasymrbrakk}\ {\isasymLongrightarrow}\ \isaconst{rim{\isacharunderscore}{\kern0pt}sEE}\ \isavar{{\isasymDelta}}\ {\isacharparenleft}{\kern0pt}\isaconst{gmsApp}\ \isavar{w}\ \isavar{x}{\isacharparenright}{\kern0pt}\ {\isacharparenleft}{\kern0pt}\isaconst{gmsApp}\ \isavar{w{\isacharprime}{\kern0pt}}\ \isavar{x{\isacharprime}{\kern0pt}}{\isacharparenright}{\kern0pt}\ {\isacharparenleft}{\kern0pt}\isaconst{gms{\isacharunderscore}{\kern0pt}subT}\ {\isacharparenleft}{\kern0pt}\isaconst{case{\isacharunderscore}{\kern0pt}nat}\ \isavar{x}\ \isaconst{gmsV}{\isacharparenright}{\kern0pt}\ \isavar{Y}{\isacharparenright}{\kern0pt}}%
}%
\SNIP{Hybrids-Paper-Statements:thm:rim-s-beta-0}{%
\isakeywordONE{thm}\isamarkupfalse%
\ rim{\isacharunderscore}{\kern0pt}s{\isacharunderscore}{\kern0pt}beta%
\isanewline%
}%
\SNIP{Hybrids-Paper-Statements:thm:rim-s-beta-1}{%
\isa{{\isasymlbrakk}\isaconst{rim{\isacharunderscore}{\kern0pt}sE}\ \isavar{{\isasymDelta}}\ \isavar{x}\ \isavar{X}{\isacharsemicolon}{\kern0pt}\ \isaconst{rim{\isacharunderscore}{\kern0pt}sE}\ {\isacharparenleft}{\kern0pt}\isavar{X}\ {\isacharhash}{\kern0pt}\ \isavar{{\isasymDelta}}{\isacharparenright}{\kern0pt}\ \isavar{y}\ \isavar{Y}{\isacharsemicolon}{\kern0pt}\ \isaconst{rim{\isacharunderscore}{\kern0pt}sT}\ \isavar{{\isasymDelta}}\ {\isacharparenleft}{\kern0pt}\isaconst{gms{\isacharunderscore}{\kern0pt}subT}\ {\isacharparenleft}{\kern0pt}\isaconst{case{\isacharunderscore}{\kern0pt}nat}\ \isavar{x}\ \isaconst{gmsV}{\isacharparenright}{\kern0pt}\ \isavar{Y}{\isacharparenright}{\kern0pt}{\isasymrbrakk}\ {\isasymLongrightarrow}\ \isaconst{rim{\isacharunderscore}{\kern0pt}sEE}\ \isavar{{\isasymDelta}}\ {\isacharparenleft}{\kern0pt}\isaconst{gmsApp}\ {\isacharparenleft}{\kern0pt}\isaconst{gmsLam}\ \isavar{y}{\isacharparenright}{\kern0pt}\ \isavar{x}{\isacharparenright}{\kern0pt}\ {\isacharparenleft}{\kern0pt}\isaconst{gms{\isacharunderscore}{\kern0pt}subO}\ {\isacharparenleft}{\kern0pt}\isaconst{case{\isacharunderscore}{\kern0pt}nat}\ \isavar{x}\ \isaconst{gmsV}{\isacharparenright}{\kern0pt}\ \isavar{y}{\isacharparenright}{\kern0pt}\ {\isacharparenleft}{\kern0pt}\isaconst{gms{\isacharunderscore}{\kern0pt}subT}\ {\isacharparenleft}{\kern0pt}\isaconst{case{\isacharunderscore}{\kern0pt}nat}\ \isavar{x}\ \isaconst{gmsV}{\isacharparenright}{\kern0pt}\ \isavar{Y}{\isacharparenright}{\kern0pt}}%
}%
\SNIP{Hybrids-Paper-Statements:thm:rim-s-conv-0}{%
\isakeywordONE{thm}\isamarkupfalse%
\ rim{\isacharunderscore}{\kern0pt}s{\isacharunderscore}{\kern0pt}conv%
\isanewline%
}%
\SNIP{Hybrids-Paper-Statements:thm:rim-s-conv-1}{%
\isa{{\isasymlbrakk}\isaconst{rim{\isacharunderscore}{\kern0pt}sE}\ \isavar{{\isasymDelta}}\ \isavar{x}\ \isavar{X}{\isacharsemicolon}{\kern0pt}\ \isaconst{rim{\isacharunderscore}{\kern0pt}sTE}\ \isavar{{\isasymDelta}}\ \isavar{X}\ \isavar{Y}{\isacharsemicolon}{\kern0pt}\ \isaconst{rim{\isacharunderscore}{\kern0pt}sT}\ \isavar{{\isasymDelta}}\ \isavar{Y}{\isasymrbrakk}\ {\isasymLongrightarrow}\ \isaconst{rim{\isacharunderscore}{\kern0pt}sE}\ \isavar{{\isasymDelta}}\ \isavar{x}\ \isavar{Y}}%
}%
\SNIP{Hybrids-Paper-Statements:thm:rim-s-convEq-0}{%
\isakeywordONE{thm}\isamarkupfalse%
\ rim{\isacharunderscore}{\kern0pt}s{\isacharunderscore}{\kern0pt}convEq%
\isanewline%
}%
\SNIP{Hybrids-Paper-Statements:thm:rim-s-convEq-1}{%
\isa{{\isasymlbrakk}\isaconst{rim{\isacharunderscore}{\kern0pt}sEE}\ \isavar{{\isasymDelta}}\ \isavar{x}\ \isavar{y}\ \isavar{X}{\isacharsemicolon}{\kern0pt}\ \isaconst{rim{\isacharunderscore}{\kern0pt}sTE}\ \isavar{{\isasymDelta}}\ \isavar{X}\ \isavar{Y}{\isacharsemicolon}{\kern0pt}\ \isaconst{rim{\isacharunderscore}{\kern0pt}sT}\ \isavar{{\isasymDelta}}\ \isavar{Y}{\isasymrbrakk}\ {\isasymLongrightarrow}\ \isaconst{rim{\isacharunderscore}{\kern0pt}sEE}\ \isavar{{\isasymDelta}}\ \isavar{x}\ \isavar{y}\ \isavar{Y}}%
}%
\SNIP{Hybrids-Paper-Statements:thm:rim-s-elTrans-0}{%
\isakeywordONE{thm}\isamarkupfalse%
\ rim{\isacharunderscore}{\kern0pt}s{\isacharunderscore}{\kern0pt}elTrans%
\isanewline%
}%
\SNIP{Hybrids-Paper-Statements:thm:rim-s-elTrans-1}{%
\isa{{\isasymlbrakk}\isaconst{rim{\isacharunderscore}{\kern0pt}sEE}\ \isavar{{\isasymDelta}}\ \isavar{x}\ \isavar{y}\ \isavar{X}{\isacharsemicolon}{\kern0pt}\ \isaconst{rim{\isacharunderscore}{\kern0pt}sEE}\ \isavar{{\isasymDelta}}\ \isavar{y}\ \isavar{z}\ \isavar{X}{\isacharsemicolon}{\kern0pt}\ \isaconst{rim{\isacharunderscore}{\kern0pt}sT}\ \isavar{{\isasymDelta}}\ \isavar{X}{\isasymrbrakk}\ {\isasymLongrightarrow}\ \isaconst{rim{\isacharunderscore}{\kern0pt}sEE}\ \isavar{{\isasymDelta}}\ \isavar{x}\ \isavar{z}\ \isavar{X}}%
}%
\SNIP{Hybrids-Paper-Statements:thm:rim-s-emp-0}{%
\isakeywordONE{thm}\isamarkupfalse%
\ rim{\isacharunderscore}{\kern0pt}s{\isacharunderscore}{\kern0pt}emp%
\isanewline%
}%
\SNIP{Hybrids-Paper-Statements:thm:rim-s-emp-1}{%
\isa{\isaconst{rim{\isacharunderscore}{\kern0pt}sC}\ {\isacharbrackleft}{\kern0pt}{\isacharbrackright}{\kern0pt}}%
}%
\SNIP{Hybrids-Paper-Statements:thm:rim-s-eta-0}{%
\isakeywordONE{thm}\isamarkupfalse%
\ rim{\isacharunderscore}{\kern0pt}s{\isacharunderscore}{\kern0pt}eta%
\isanewline%
}%
\SNIP{Hybrids-Paper-Statements:thm:rim-s-eta-1}{%
\isa{{\isasymlbrakk}\isaconst{rim{\isacharunderscore}{\kern0pt}sE}\ \isavar{{\isasymDelta}}\ \isavar{w}\ {\isacharparenleft}{\kern0pt}\isaconst{gmsPi}\ \isavar{X}\ \isavar{Y}{\isacharparenright}{\kern0pt}{\isacharsemicolon}{\kern0pt}\ \isaconst{rim{\isacharunderscore}{\kern0pt}sT}\ \isavar{{\isasymDelta}}\ {\isacharparenleft}{\kern0pt}\isaconst{gmsPi}\ \isavar{X}\ \isavar{Y}{\isacharparenright}{\kern0pt}{\isasymrbrakk}\ {\isasymLongrightarrow}\ \isaconst{rim{\isacharunderscore}{\kern0pt}sEE}\ \isavar{{\isasymDelta}}\ {\isacharparenleft}{\kern0pt}\isaconst{gmsLam}\ {\isacharparenleft}{\kern0pt}\isaconst{gmsApp}\ {\isacharparenleft}{\kern0pt}\isaconst{gms{\isacharunderscore}{\kern0pt}subO}\ {\isacharparenleft}{\kern0pt}{\isasymlambda}\isabound{j}{\isachardot}{\kern0pt}\ \isaconst{gmsV}\ {\isacharparenleft}{\kern0pt}\isaconst{Suc}\ \isabound{j}{\isacharparenright}{\kern0pt}{\isacharparenright}{\kern0pt}\ \isavar{w}{\isacharparenright}{\kern0pt}\ {\isacharparenleft}{\kern0pt}\isaconst{gmsV}\ {\isadigit{0}}{\isacharparenright}{\kern0pt}{\isacharparenright}{\kern0pt}{\isacharparenright}{\kern0pt}\ \isavar{w}\ {\isacharparenleft}{\kern0pt}\isaconst{gmsPi}\ \isavar{X}\ \isavar{Y}{\isacharparenright}{\kern0pt}}%
}%
\SNIP{Hybrids-Paper-Statements:thm:rim-s-ext-0}{%
\isakeywordONE{thm}\isamarkupfalse%
\ rim{\isacharunderscore}{\kern0pt}s{\isacharunderscore}{\kern0pt}ext%
\isanewline%
}%
\SNIP{Hybrids-Paper-Statements:thm:rim-s-ext-1}{%
\isa{{\isasymlbrakk}\isaconst{rim{\isacharunderscore}{\kern0pt}sC}\ \isavar{{\isasymDelta}}{\isacharsemicolon}{\kern0pt}\ \isaconst{rim{\isacharunderscore}{\kern0pt}sT}\ \isavar{{\isasymDelta}}\ \isavar{X}{\isasymrbrakk}\ {\isasymLongrightarrow}\ \isaconst{rim{\isacharunderscore}{\kern0pt}sC}\ {\isacharparenleft}{\kern0pt}\isavar{X}\ {\isacharhash}{\kern0pt}\ \isavar{{\isasymDelta}}{\isacharparenright}{\kern0pt}}%
}%
\SNIP{Hybrids-Paper-Statements:thm:rim-s-idRefl-0}{%
\isakeywordONE{thm}\isamarkupfalse%
\ rim{\isacharunderscore}{\kern0pt}s{\isacharunderscore}{\kern0pt}idRefl%
\isanewline%
}%
\SNIP{Hybrids-Paper-Statements:thm:rim-s-idRefl-1}{%
\isa{{\isasymlbrakk}\isaconst{rim{\isacharunderscore}{\kern0pt}sE}\ \isavar{{\isasymDelta}}\ \isavar{w}\ {\isacharparenleft}{\kern0pt}\isaconst{gmsId}\ \isavar{X}\ \isavar{x}\ \isavar{y}{\isacharparenright}{\kern0pt}{\isacharsemicolon}{\kern0pt}\ \isaconst{rim{\isacharunderscore}{\kern0pt}sT}\ \isavar{{\isasymDelta}}\ \isavar{X}{\isasymrbrakk}\ {\isasymLongrightarrow}\ \isaconst{rim{\isacharunderscore}{\kern0pt}sEE}\ \isavar{{\isasymDelta}}\ \isavar{x}\ \isavar{y}\ \isavar{X}}%
}%
\SNIP{Hybrids-Paper-Statements:thm:rim-s-lamEq-0}{%
\isakeywordONE{thm}\isamarkupfalse%
\ rim{\isacharunderscore}{\kern0pt}s{\isacharunderscore}{\kern0pt}lamEq%
\isanewline%
}%
\SNIP{Hybrids-Paper-Statements:thm:rim-s-lamEq-1}{%
\isa{{\isasymlbrakk}\isaconst{rim{\isacharunderscore}{\kern0pt}sEE}\ {\isacharparenleft}{\kern0pt}\isavar{X}\ {\isacharhash}{\kern0pt}\ \isavar{{\isasymDelta}}{\isacharparenright}{\kern0pt}\ \isavar{y}\ \isavar{y{\isacharprime}{\kern0pt}}\ \isavar{Y}{\isacharsemicolon}{\kern0pt}\ \isaconst{rim{\isacharunderscore}{\kern0pt}sT}\ \isavar{{\isasymDelta}}\ {\isacharparenleft}{\kern0pt}\isaconst{gmsPi}\ \isavar{X}\ \isavar{Y}{\isacharparenright}{\kern0pt}{\isasymrbrakk}\ {\isasymLongrightarrow}\ \isaconst{rim{\isacharunderscore}{\kern0pt}sEE}\ \isavar{{\isasymDelta}}\ {\isacharparenleft}{\kern0pt}\isaconst{gmsLam}\ \isavar{y}{\isacharparenright}{\kern0pt}\ {\isacharparenleft}{\kern0pt}\isaconst{gmsLam}\ \isavar{y{\isacharprime}{\kern0pt}}{\isacharparenright}{\kern0pt}\ {\isacharparenleft}{\kern0pt}\isaconst{gmsPi}\ \isavar{X}\ \isavar{Y}{\isacharparenright}{\kern0pt}}%
}%
\SNIP{Hybrids-Paper-Statements:thm:rim-s-lamI-0}{%
\isakeywordONE{thm}\isamarkupfalse%
\ rim{\isacharunderscore}{\kern0pt}s{\isacharunderscore}{\kern0pt}lamI%
\isanewline%
}%
\SNIP{Hybrids-Paper-Statements:thm:rim-s-lamI-1}{%
\isa{{\isasymlbrakk}\isaconst{rim{\isacharunderscore}{\kern0pt}sE}\ {\isacharparenleft}{\kern0pt}\isavar{X}\ {\isacharhash}{\kern0pt}\ \isavar{{\isasymDelta}}{\isacharparenright}{\kern0pt}\ \isavar{y}\ \isavar{Y}{\isacharsemicolon}{\kern0pt}\ \isaconst{rim{\isacharunderscore}{\kern0pt}sT}\ \isavar{{\isasymDelta}}\ {\isacharparenleft}{\kern0pt}\isaconst{gmsPi}\ \isavar{X}\ \isavar{Y}{\isacharparenright}{\kern0pt}{\isasymrbrakk}\ {\isasymLongrightarrow}\ \isaconst{rim{\isacharunderscore}{\kern0pt}sE}\ \isavar{{\isasymDelta}}\ {\isacharparenleft}{\kern0pt}\isaconst{gmsLam}\ \isavar{y}{\isacharparenright}{\kern0pt}\ {\isacharparenleft}{\kern0pt}\isaconst{gmsPi}\ \isavar{X}\ \isavar{Y}{\isacharparenright}{\kern0pt}}%
}%
\SNIP{Hybrids-Paper-Statements:thm:rim-s-natF-0}{%
\isakeywordONE{thm}\isamarkupfalse%
\ rim{\isacharunderscore}{\kern0pt}s{\isacharunderscore}{\kern0pt}natF%
\isanewline%
}%
\SNIP{Hybrids-Paper-Statements:thm:rim-s-natF-1}{%
\isa{\isaconst{rim{\isacharunderscore}{\kern0pt}sC}\ \isavar{{\isasymDelta}}\ {\isasymLongrightarrow}\ \isaconst{rim{\isacharunderscore}{\kern0pt}sT}\ \isavar{{\isasymDelta}}\ \isaconst{gmsNat}}%
}%
\SNIP{Hybrids-Paper-Statements:thm:rim-s-piEq-0}{%
\isakeywordONE{thm}\isamarkupfalse%
\ rim{\isacharunderscore}{\kern0pt}s{\isacharunderscore}{\kern0pt}piEq%
\isanewline%
}%
\SNIP{Hybrids-Paper-Statements:thm:rim-s-piEq-1}{%
\isa{{\isasymlbrakk}\isafree{adm}\ \isavar{X}{\isacharsemicolon}{\kern0pt}\ \isafree{adm}\ \isavar{X{\isacharprime}{\kern0pt}}{\isacharsemicolon}{\kern0pt}\ \isaconst{rim{\isacharunderscore}{\kern0pt}sTE}\ \isavar{{\isasymDelta}}\ \isavar{X}\ \isavar{X{\isacharprime}{\kern0pt}}{\isacharsemicolon}{\kern0pt}\ \isaconst{rim{\isacharunderscore}{\kern0pt}sTE}\ {\isacharparenleft}{\kern0pt}\isavar{X}\ {\isacharhash}{\kern0pt}\ \isavar{{\isasymDelta}}{\isacharparenright}{\kern0pt}\ \isavar{Y}\ \isavar{Y{\isacharprime}{\kern0pt}}{\isasymrbrakk}\ {\isasymLongrightarrow}\ \isaconst{rim{\isacharunderscore}{\kern0pt}sTE}\ \isavar{{\isasymDelta}}\ {\isacharparenleft}{\kern0pt}\isaconst{gmsPi}\ \isavar{X}\ \isavar{Y}{\isacharparenright}{\kern0pt}\ {\isacharparenleft}{\kern0pt}\isaconst{gmsPi}\ \isavar{X{\isacharprime}{\kern0pt}}\ \isavar{Y{\isacharprime}{\kern0pt}}{\isacharparenright}{\kern0pt}}%
}%
\SNIP{Hybrids-Paper-Statements:thm:rim-s-piF-0}{%
\isakeywordONE{thm}\isamarkupfalse%
\ rim{\isacharunderscore}{\kern0pt}s{\isacharunderscore}{\kern0pt}piF%
\isanewline%
}%
\SNIP{Hybrids-Paper-Statements:thm:rim-s-piF-1}{%
\isa{{\isasymlbrakk}\isafree{adm}\ \isavar{X}{\isacharsemicolon}{\kern0pt}\ \isaconst{rim{\isacharunderscore}{\kern0pt}sT}\ \isavar{{\isasymDelta}}\ \isavar{X}{\isacharsemicolon}{\kern0pt}\ \isaconst{rim{\isacharunderscore}{\kern0pt}sT}\ {\isacharparenleft}{\kern0pt}\isavar{X}\ {\isacharhash}{\kern0pt}\ \isavar{{\isasymDelta}}{\isacharparenright}{\kern0pt}\ \isavar{Y}{\isasymrbrakk}\ {\isasymLongrightarrow}\ \isaconst{rim{\isacharunderscore}{\kern0pt}sT}\ \isavar{{\isasymDelta}}\ {\isacharparenleft}{\kern0pt}\isaconst{gmsPi}\ \isavar{X}\ \isavar{Y}{\isacharparenright}{\kern0pt}}%
}%
\SNIP{Hybrids-Paper-Statements:thm:rim-s-recBeta0-0}{%
\isakeywordONE{thm}\isamarkupfalse%
\ rim{\isacharunderscore}{\kern0pt}s{\isacharunderscore}{\kern0pt}recBeta{\isadigit{0}}%
\isanewline%
}%
\SNIP{Hybrids-Paper-Statements:thm:rim-s-recBeta0-1}{%
\isa{{\isasymlbrakk}\isaconst{rim{\isacharunderscore}{\kern0pt}sE}\ \isavar{{\isasymDelta}}\ \isavar{y}\ {\isacharparenleft}{\kern0pt}\isaconst{gms{\isacharunderscore}{\kern0pt}subT}\ {\isacharparenleft}{\kern0pt}\isaconst{case{\isacharunderscore}{\kern0pt}nat}\ \isaconst{gmsZero}\ \isaconst{gmsV}{\isacharparenright}{\kern0pt}\ \isavar{Zm}{\isacharparenright}{\kern0pt}{\isacharsemicolon}{\kern0pt}\ \isaconst{rim{\isacharunderscore}{\kern0pt}sE}\ {\isacharparenleft}{\kern0pt}\isavar{Zm}\ {\isacharhash}{\kern0pt}\ \isaconst{gmsNat}\ {\isacharhash}{\kern0pt}\ \isavar{{\isasymDelta}}{\isacharparenright}{\kern0pt}\ \isavar{z}\ {\isacharparenleft}{\kern0pt}\isaconst{gms{\isacharunderscore}{\kern0pt}subT}\ {\isacharparenleft}{\kern0pt}\isaconst{case{\isacharunderscore}{\kern0pt}nat}\ {\isacharparenleft}{\kern0pt}\isaconst{gmsSuc}\ {\isacharparenleft}{\kern0pt}\isaconst{gmsV}\ {\isacharparenleft}{\kern0pt}\isaconst{Suc}\ {\isadigit{0}}{\isacharparenright}{\kern0pt}{\isacharparenright}{\kern0pt}{\isacharparenright}{\kern0pt}\ {\isacharparenleft}{\kern0pt}{\isasymlambda}\isabound{i}{\isachardot}{\kern0pt}\ \isaconst{gmsV}\ {\isacharparenleft}{\kern0pt}\isaconst{Suc}\ {\isacharparenleft}{\kern0pt}\isaconst{Suc}\ \isabound{i}{\isacharparenright}{\kern0pt}{\isacharparenright}{\kern0pt}{\isacharparenright}{\kern0pt}{\isacharparenright}{\kern0pt}\ \isavar{Zm}{\isacharparenright}{\kern0pt}{\isacharsemicolon}{\kern0pt}\ \isaconst{rim{\isacharunderscore}{\kern0pt}sT}\ \isavar{{\isasymDelta}}\ {\isacharparenleft}{\kern0pt}\isaconst{gms{\isacharunderscore}{\kern0pt}subT}\ {\isacharparenleft}{\kern0pt}\isaconst{case{\isacharunderscore}{\kern0pt}nat}\ \isaconst{gmsZero}\ \isaconst{gmsV}{\isacharparenright}{\kern0pt}\ \isavar{Zm}{\isacharparenright}{\kern0pt}{\isasymrbrakk}\ {\isasymLongrightarrow}\ \isaconst{rim{\isacharunderscore}{\kern0pt}sEE}\ \isavar{{\isasymDelta}}\ {\isacharparenleft}{\kern0pt}\isaconst{gmsRec}\ \isaconst{gmsZero}\ \isavar{y}\ \isavar{z}{\isacharparenright}{\kern0pt}\ \isavar{y}\ {\isacharparenleft}{\kern0pt}\isaconst{gms{\isacharunderscore}{\kern0pt}subT}\ {\isacharparenleft}{\kern0pt}\isaconst{case{\isacharunderscore}{\kern0pt}nat}\ \isaconst{gmsZero}\ \isaconst{gmsV}{\isacharparenright}{\kern0pt}\ \isavar{Zm}{\isacharparenright}{\kern0pt}}%
}%
\SNIP{Hybrids-Paper-Statements:thm:rim-s-recBetaS-0}{%
\isakeywordONE{thm}\isamarkupfalse%
\ rim{\isacharunderscore}{\kern0pt}s{\isacharunderscore}{\kern0pt}recBetaS%
\isanewline%
}%
\SNIP{Hybrids-Paper-Statements:thm:rim-s-recBetaS-1}{%
\isa{{\isasymlbrakk}\isaconst{rim{\isacharunderscore}{\kern0pt}sE}\ \isavar{{\isasymDelta}}\ \isavar{x}\ \isaconst{gmsNat}{\isacharsemicolon}{\kern0pt}\ \isaconst{rim{\isacharunderscore}{\kern0pt}sE}\ \isavar{{\isasymDelta}}\ \isavar{y}\ {\isacharparenleft}{\kern0pt}\isaconst{gms{\isacharunderscore}{\kern0pt}subT}\ {\isacharparenleft}{\kern0pt}\isaconst{case{\isacharunderscore}{\kern0pt}nat}\ \isaconst{gmsZero}\ \isaconst{gmsV}{\isacharparenright}{\kern0pt}\ \isavar{Zm}{\isacharparenright}{\kern0pt}{\isacharsemicolon}{\kern0pt}\ \isaconst{rim{\isacharunderscore}{\kern0pt}sE}\ {\isacharparenleft}{\kern0pt}\isavar{Zm}\ {\isacharhash}{\kern0pt}\ \isaconst{gmsNat}\ {\isacharhash}{\kern0pt}\ \isavar{{\isasymDelta}}{\isacharparenright}{\kern0pt}\ \isavar{z}\ {\isacharparenleft}{\kern0pt}\isaconst{gms{\isacharunderscore}{\kern0pt}subT}\ {\isacharparenleft}{\kern0pt}\isaconst{case{\isacharunderscore}{\kern0pt}nat}\ {\isacharparenleft}{\kern0pt}\isaconst{gmsSuc}\ {\isacharparenleft}{\kern0pt}\isaconst{gmsV}\ {\isacharparenleft}{\kern0pt}\isaconst{Suc}\ {\isadigit{0}}{\isacharparenright}{\kern0pt}{\isacharparenright}{\kern0pt}{\isacharparenright}{\kern0pt}\ {\isacharparenleft}{\kern0pt}{\isasymlambda}\isabound{i}{\isachardot}{\kern0pt}\ \isaconst{gmsV}\ {\isacharparenleft}{\kern0pt}\isaconst{Suc}\ {\isacharparenleft}{\kern0pt}\isaconst{Suc}\ \isabound{i}{\isacharparenright}{\kern0pt}{\isacharparenright}{\kern0pt}{\isacharparenright}{\kern0pt}{\isacharparenright}{\kern0pt}\ \isavar{Zm}{\isacharparenright}{\kern0pt}{\isacharsemicolon}{\kern0pt}\ \isaconst{rim{\isacharunderscore}{\kern0pt}sT}\ \isavar{{\isasymDelta}}\ {\isacharparenleft}{\kern0pt}\isaconst{gms{\isacharunderscore}{\kern0pt}subT}\ {\isacharparenleft}{\kern0pt}\isaconst{case{\isacharunderscore}{\kern0pt}nat}\ {\isacharparenleft}{\kern0pt}\isaconst{gmsSuc}\ \isavar{x}{\isacharparenright}{\kern0pt}\ \isaconst{gmsV}{\isacharparenright}{\kern0pt}\ \isavar{Zm}{\isacharparenright}{\kern0pt}{\isasymrbrakk}\ {\isasymLongrightarrow}\ \isaconst{rim{\isacharunderscore}{\kern0pt}sEE}\ \isavar{{\isasymDelta}}\ {\isacharparenleft}{\kern0pt}\isaconst{gmsRec}\ {\isacharparenleft}{\kern0pt}\isaconst{gmsSuc}\ \isavar{x}{\isacharparenright}{\kern0pt}\ \isavar{y}\ \isavar{z}{\isacharparenright}{\kern0pt}\ {\isacharparenleft}{\kern0pt}\isaconst{gms{\isacharunderscore}{\kern0pt}subO}\ {\isacharparenleft}{\kern0pt}\isaconst{case{\isacharunderscore}{\kern0pt}nat}\ {\isacharparenleft}{\kern0pt}\isaconst{gmsRec}\ \isavar{x}\ \isavar{y}\ \isavar{z}{\isacharparenright}{\kern0pt}\ {\isacharparenleft}{\kern0pt}\isaconst{case{\isacharunderscore}{\kern0pt}nat}\ \isavar{x}\ \isaconst{gmsV}{\isacharparenright}{\kern0pt}{\isacharparenright}{\kern0pt}\ \isavar{z}{\isacharparenright}{\kern0pt}\ {\isacharparenleft}{\kern0pt}\isaconst{gms{\isacharunderscore}{\kern0pt}subT}\ {\isacharparenleft}{\kern0pt}\isaconst{case{\isacharunderscore}{\kern0pt}nat}\ {\isacharparenleft}{\kern0pt}\isaconst{gmsSuc}\ \isavar{x}{\isacharparenright}{\kern0pt}\ \isaconst{gmsV}{\isacharparenright}{\kern0pt}\ \isavar{Zm}{\isacharparenright}{\kern0pt}}%
}%
\SNIP{Hybrids-Paper-Statements:thm:rim-s-recE-0}{%
\isakeywordONE{thm}\isamarkupfalse%
\ rim{\isacharunderscore}{\kern0pt}s{\isacharunderscore}{\kern0pt}recE%
\isanewline%
}%
\SNIP{Hybrids-Paper-Statements:thm:rim-s-recE-1}{%
\isa{{\isasymlbrakk}\isaconst{rim{\isacharunderscore}{\kern0pt}sE}\ \isavar{{\isasymDelta}}\ \isavar{w}\ \isaconst{gmsNat}{\isacharsemicolon}{\kern0pt}\ \isaconst{rim{\isacharunderscore}{\kern0pt}sE}\ \isavar{{\isasymDelta}}\ \isavar{y}\ {\isacharparenleft}{\kern0pt}\isaconst{gms{\isacharunderscore}{\kern0pt}subT}\ {\isacharparenleft}{\kern0pt}\isaconst{case{\isacharunderscore}{\kern0pt}nat}\ \isaconst{gmsZero}\ \isaconst{gmsV}{\isacharparenright}{\kern0pt}\ \isavar{Zm}{\isacharparenright}{\kern0pt}{\isacharsemicolon}{\kern0pt}\ \isaconst{rim{\isacharunderscore}{\kern0pt}sE}\ {\isacharparenleft}{\kern0pt}\isavar{Zm}\ {\isacharhash}{\kern0pt}\ \isaconst{gmsNat}\ {\isacharhash}{\kern0pt}\ \isavar{{\isasymDelta}}{\isacharparenright}{\kern0pt}\ \isavar{z}\ {\isacharparenleft}{\kern0pt}\isaconst{gms{\isacharunderscore}{\kern0pt}subT}\ {\isacharparenleft}{\kern0pt}\isaconst{case{\isacharunderscore}{\kern0pt}nat}\ {\isacharparenleft}{\kern0pt}\isaconst{gmsSuc}\ {\isacharparenleft}{\kern0pt}\isaconst{gmsV}\ {\isacharparenleft}{\kern0pt}\isaconst{Suc}\ {\isadigit{0}}{\isacharparenright}{\kern0pt}{\isacharparenright}{\kern0pt}{\isacharparenright}{\kern0pt}\ {\isacharparenleft}{\kern0pt}{\isasymlambda}\isabound{i}{\isachardot}{\kern0pt}\ \isaconst{gmsV}\ {\isacharparenleft}{\kern0pt}\isaconst{Suc}\ {\isacharparenleft}{\kern0pt}\isaconst{Suc}\ \isabound{i}{\isacharparenright}{\kern0pt}{\isacharparenright}{\kern0pt}{\isacharparenright}{\kern0pt}{\isacharparenright}{\kern0pt}\ \isavar{Zm}{\isacharparenright}{\kern0pt}{\isacharsemicolon}{\kern0pt}\ \isaconst{rim{\isacharunderscore}{\kern0pt}sT}\ \isavar{{\isasymDelta}}\ {\isacharparenleft}{\kern0pt}\isaconst{gms{\isacharunderscore}{\kern0pt}subT}\ {\isacharparenleft}{\kern0pt}\isaconst{case{\isacharunderscore}{\kern0pt}nat}\ \isavar{w}\ \isaconst{gmsV}{\isacharparenright}{\kern0pt}\ \isavar{Zm}{\isacharparenright}{\kern0pt}{\isasymrbrakk}\ {\isasymLongrightarrow}\ \isaconst{rim{\isacharunderscore}{\kern0pt}sE}\ \isavar{{\isasymDelta}}\ {\isacharparenleft}{\kern0pt}\isaconst{gmsRec}\ \isavar{w}\ \isavar{y}\ \isavar{z}{\isacharparenright}{\kern0pt}\ {\isacharparenleft}{\kern0pt}\isaconst{gms{\isacharunderscore}{\kern0pt}subT}\ {\isacharparenleft}{\kern0pt}\isaconst{case{\isacharunderscore}{\kern0pt}nat}\ \isavar{w}\ \isaconst{gmsV}{\isacharparenright}{\kern0pt}\ \isavar{Zm}{\isacharparenright}{\kern0pt}}%
}%
\SNIP{Hybrids-Paper-Statements:thm:rim-s-recEq-0}{%
\isakeywordONE{thm}\isamarkupfalse%
\ rim{\isacharunderscore}{\kern0pt}s{\isacharunderscore}{\kern0pt}recEq%
\isanewline%
}%
\SNIP{Hybrids-Paper-Statements:thm:rim-s-recEq-1}{%
\isa{{\isasymlbrakk}\isaconst{rim{\isacharunderscore}{\kern0pt}sEE}\ \isavar{{\isasymDelta}}\ \isavar{w}\ \isavar{w{\isacharprime}{\kern0pt}}\ \isaconst{gmsNat}{\isacharsemicolon}{\kern0pt}\ \isaconst{rim{\isacharunderscore}{\kern0pt}sEE}\ \isavar{{\isasymDelta}}\ \isavar{y}\ \isavar{y{\isacharprime}{\kern0pt}}\ {\isacharparenleft}{\kern0pt}\isaconst{gms{\isacharunderscore}{\kern0pt}subT}\ {\isacharparenleft}{\kern0pt}\isaconst{case{\isacharunderscore}{\kern0pt}nat}\ \isaconst{gmsZero}\ \isaconst{gmsV}{\isacharparenright}{\kern0pt}\ \isavar{Zm}{\isacharparenright}{\kern0pt}{\isacharsemicolon}{\kern0pt}\ \isaconst{rim{\isacharunderscore}{\kern0pt}sEE}\ {\isacharparenleft}{\kern0pt}\isavar{Zm}\ {\isacharhash}{\kern0pt}\ \isaconst{gmsNat}\ {\isacharhash}{\kern0pt}\ \isavar{{\isasymDelta}}{\isacharparenright}{\kern0pt}\ \isavar{z}\ \isavar{z{\isacharprime}{\kern0pt}}\ {\isacharparenleft}{\kern0pt}\isaconst{gms{\isacharunderscore}{\kern0pt}subT}\ {\isacharparenleft}{\kern0pt}\isaconst{case{\isacharunderscore}{\kern0pt}nat}\ {\isacharparenleft}{\kern0pt}\isaconst{gmsSuc}\ {\isacharparenleft}{\kern0pt}\isaconst{gmsV}\ {\isacharparenleft}{\kern0pt}\isaconst{Suc}\ {\isadigit{0}}{\isacharparenright}{\kern0pt}{\isacharparenright}{\kern0pt}{\isacharparenright}{\kern0pt}\ {\isacharparenleft}{\kern0pt}{\isasymlambda}\isabound{i}{\isachardot}{\kern0pt}\ \isaconst{gmsV}\ {\isacharparenleft}{\kern0pt}\isaconst{Suc}\ {\isacharparenleft}{\kern0pt}\isaconst{Suc}\ \isabound{i}{\isacharparenright}{\kern0pt}{\isacharparenright}{\kern0pt}{\isacharparenright}{\kern0pt}{\isacharparenright}{\kern0pt}\ \isavar{Zm}{\isacharparenright}{\kern0pt}{\isacharsemicolon}{\kern0pt}\ \isaconst{rim{\isacharunderscore}{\kern0pt}sT}\ \isavar{{\isasymDelta}}\ {\isacharparenleft}{\kern0pt}\isaconst{gms{\isacharunderscore}{\kern0pt}subT}\ {\isacharparenleft}{\kern0pt}\isaconst{case{\isacharunderscore}{\kern0pt}nat}\ \isavar{w}\ \isaconst{gmsV}{\isacharparenright}{\kern0pt}\ \isavar{Zm}{\isacharparenright}{\kern0pt}{\isasymrbrakk}\ {\isasymLongrightarrow}\ \isaconst{rim{\isacharunderscore}{\kern0pt}sEE}\ \isavar{{\isasymDelta}}\ {\isacharparenleft}{\kern0pt}\isaconst{gmsRec}\ \isavar{w}\ \isavar{y}\ \isavar{z}{\isacharparenright}{\kern0pt}\ {\isacharparenleft}{\kern0pt}\isaconst{gmsRec}\ \isavar{w{\isacharprime}{\kern0pt}}\ \isavar{y{\isacharprime}{\kern0pt}}\ \isavar{z{\isacharprime}{\kern0pt}}{\isacharparenright}{\kern0pt}\ {\isacharparenleft}{\kern0pt}\isaconst{gms{\isacharunderscore}{\kern0pt}subT}\ {\isacharparenleft}{\kern0pt}\isaconst{case{\isacharunderscore}{\kern0pt}nat}\ \isavar{w}\ \isaconst{gmsV}{\isacharparenright}{\kern0pt}\ \isavar{Zm}{\isacharparenright}{\kern0pt}}%
}%
\SNIP{Hybrids-Paper-Statements:thm:rim-s-reflI-0}{%
\isakeywordONE{thm}\isamarkupfalse%
\ rim{\isacharunderscore}{\kern0pt}s{\isacharunderscore}{\kern0pt}reflI%
\isanewline%
}%
\SNIP{Hybrids-Paper-Statements:thm:rim-s-reflI-1}{%
\isa{{\isasymlbrakk}\isaconst{rim{\isacharunderscore}{\kern0pt}sEE}\ \isavar{{\isasymDelta}}\ \isavar{x}\ \isavar{y}\ \isavar{X}{\isacharsemicolon}{\kern0pt}\ \isaconst{rim{\isacharunderscore}{\kern0pt}sT}\ \isavar{{\isasymDelta}}\ {\isacharparenleft}{\kern0pt}\isaconst{gmsId}\ \isavar{X}\ \isavar{x}\ \isavar{y}{\isacharparenright}{\kern0pt}{\isasymrbrakk}\ {\isasymLongrightarrow}\ \isaconst{rim{\isacharunderscore}{\kern0pt}sE}\ \isavar{{\isasymDelta}}\ \isaconst{gmsRefl}\ {\isacharparenleft}{\kern0pt}\isaconst{gmsId}\ \isavar{X}\ \isavar{x}\ \isavar{y}{\isacharparenright}{\kern0pt}}%
}%
\SNIP{Hybrids-Paper-Statements:thm:rim-s-subTy-0}{%
\isakeywordONE{thm}\isamarkupfalse%
\ rim{\isacharunderscore}{\kern0pt}s{\isacharunderscore}{\kern0pt}subTy%
\isanewline%
}%
\SNIP{Hybrids-Paper-Statements:thm:rim-s-subTy-1}{%
\isa{{\isasymlbrakk}\isaconst{rim{\isacharunderscore}{\kern0pt}sE}\ \isavar{{\isasymDelta}}\ \isavar{x}\ \isavar{X}{\isacharsemicolon}{\kern0pt}\ \isaconst{rim{\isacharunderscore}{\kern0pt}sT}\ {\isacharparenleft}{\kern0pt}\isavar{X}\ {\isacharhash}{\kern0pt}\ \isavar{{\isasymDelta}}{\isacharparenright}{\kern0pt}\ \isavar{Y}{\isasymrbrakk}\ {\isasymLongrightarrow}\ \isaconst{rim{\isacharunderscore}{\kern0pt}sT}\ \isavar{{\isasymDelta}}\ {\isacharparenleft}{\kern0pt}\isaconst{gms{\isacharunderscore}{\kern0pt}subT}\ {\isacharparenleft}{\kern0pt}\isaconst{case{\isacharunderscore}{\kern0pt}nat}\ \isavar{x}\ \isaconst{gmsV}{\isacharparenright}{\kern0pt}\ \isavar{Y}{\isacharparenright}{\kern0pt}}%
}%
\SNIP{Hybrids-Paper-Statements:thm:rim-s-subTyEq-0}{%
\isakeywordONE{thm}\isamarkupfalse%
\ rim{\isacharunderscore}{\kern0pt}s{\isacharunderscore}{\kern0pt}subTyEq%
\isanewline%
}%
\SNIP{Hybrids-Paper-Statements:thm:rim-s-subTyEq-1}{%
\isa{{\isasymlbrakk}\isaconst{rim{\isacharunderscore}{\kern0pt}sEE}\ \isavar{{\isasymDelta}}\ \isavar{x}\ \isavar{x{\isacharprime}{\kern0pt}}\ \isavar{X}{\isacharsemicolon}{\kern0pt}\ \isaconst{rim{\isacharunderscore}{\kern0pt}sTE}\ {\isacharparenleft}{\kern0pt}\isavar{X}\ {\isacharhash}{\kern0pt}\ \isavar{{\isasymDelta}}{\isacharparenright}{\kern0pt}\ \isavar{Y}\ \isavar{Y{\isacharprime}{\kern0pt}}{\isasymrbrakk}\ {\isasymLongrightarrow}\ \isaconst{rim{\isacharunderscore}{\kern0pt}sTE}\ \isavar{{\isasymDelta}}\ {\isacharparenleft}{\kern0pt}\isaconst{gms{\isacharunderscore}{\kern0pt}subT}\ {\isacharparenleft}{\kern0pt}\isaconst{case{\isacharunderscore}{\kern0pt}nat}\ \isavar{x}\ \isaconst{gmsV}{\isacharparenright}{\kern0pt}\ \isavar{Y}{\isacharparenright}{\kern0pt}\ {\isacharparenleft}{\kern0pt}\isaconst{gms{\isacharunderscore}{\kern0pt}subT}\ {\isacharparenleft}{\kern0pt}\isaconst{case{\isacharunderscore}{\kern0pt}nat}\ \isavar{x{\isacharprime}{\kern0pt}}\ \isaconst{gmsV}{\isacharparenright}{\kern0pt}\ \isavar{Y{\isacharprime}{\kern0pt}}{\isacharparenright}{\kern0pt}}%
}%
\SNIP{Hybrids-Paper-Statements:thm:rim-s-sucEq-0}{%
\isakeywordONE{thm}\isamarkupfalse%
\ rim{\isacharunderscore}{\kern0pt}s{\isacharunderscore}{\kern0pt}sucEq%
\isanewline%
}%
\SNIP{Hybrids-Paper-Statements:thm:rim-s-sucEq-1}{%
\isa{{\isasymlbrakk}\isaconst{rim{\isacharunderscore}{\kern0pt}sEE}\ \isavar{{\isasymDelta}}\ \isavar{x}\ \isavar{x{\isacharprime}{\kern0pt}}\ \isaconst{gmsNat}{\isacharsemicolon}{\kern0pt}\ \isaconst{rim{\isacharunderscore}{\kern0pt}sT}\ \isavar{{\isasymDelta}}\ \isaconst{gmsNat}{\isasymrbrakk}\ {\isasymLongrightarrow}\ \isaconst{rim{\isacharunderscore}{\kern0pt}sEE}\ \isavar{{\isasymDelta}}\ {\isacharparenleft}{\kern0pt}\isaconst{gmsSuc}\ \isavar{x}{\isacharparenright}{\kern0pt}\ {\isacharparenleft}{\kern0pt}\isaconst{gmsSuc}\ \isavar{x{\isacharprime}{\kern0pt}}{\isacharparenright}{\kern0pt}\ \isaconst{gmsNat}}%
}%
\SNIP{Hybrids-Paper-Statements:thm:rim-s-sucI-0}{%
\isakeywordONE{thm}\isamarkupfalse%
\ rim{\isacharunderscore}{\kern0pt}s{\isacharunderscore}{\kern0pt}sucI%
\isanewline%
}%
\SNIP{Hybrids-Paper-Statements:thm:rim-s-sucI-1}{%
\isa{{\isasymlbrakk}\isaconst{rim{\isacharunderscore}{\kern0pt}sE}\ \isavar{{\isasymDelta}}\ \isavar{x}\ \isaconst{gmsNat}{\isacharsemicolon}{\kern0pt}\ \isaconst{rim{\isacharunderscore}{\kern0pt}sT}\ \isavar{{\isasymDelta}}\ \isaconst{gmsNat}{\isasymrbrakk}\ {\isasymLongrightarrow}\ \isaconst{rim{\isacharunderscore}{\kern0pt}sE}\ \isavar{{\isasymDelta}}\ {\isacharparenleft}{\kern0pt}\isaconst{gmsSuc}\ \isavar{x}{\isacharparenright}{\kern0pt}\ \isaconst{gmsNat}}%
}%
\SNIP{Hybrids-Paper-Statements:thm:rim-s-tyRefl-0}{%
\isakeywordONE{thm}\isamarkupfalse%
\ rim{\isacharunderscore}{\kern0pt}s{\isacharunderscore}{\kern0pt}tyRefl%
\isanewline%
}%
\SNIP{Hybrids-Paper-Statements:thm:rim-s-tyRefl-1}{%
\isa{\isaconst{rim{\isacharunderscore}{\kern0pt}sT}\ \isavar{{\isasymDelta}}\ \isavar{X}\ {\isasymLongrightarrow}\ \isaconst{rim{\isacharunderscore}{\kern0pt}sTE}\ \isavar{{\isasymDelta}}\ \isavar{X}\ \isavar{X}}%
}%
\SNIP{Hybrids-Paper-Statements:thm:rim-s-uip-0}{%
\isakeywordONE{thm}\isamarkupfalse%
\ rim{\isacharunderscore}{\kern0pt}s{\isacharunderscore}{\kern0pt}uip%
\isanewline%
}%
\SNIP{Hybrids-Paper-Statements:thm:rim-s-uip-1}{%
\isa{{\isasymlbrakk}\isaconst{rim{\isacharunderscore}{\kern0pt}sE}\ \isavar{{\isasymDelta}}\ \isavar{w}\ {\isacharparenleft}{\kern0pt}\isaconst{gmsId}\ \isavar{X}\ \isavar{x}\ \isavar{y}{\isacharparenright}{\kern0pt}{\isacharsemicolon}{\kern0pt}\ \isaconst{rim{\isacharunderscore}{\kern0pt}sT}\ \isavar{{\isasymDelta}}\ \isavar{X}{\isacharsemicolon}{\kern0pt}\ \isaconst{rim{\isacharunderscore}{\kern0pt}sE}\ \isavar{{\isasymDelta}}\ \isavar{x}\ \isavar{X}{\isacharsemicolon}{\kern0pt}\ \isaconst{rim{\isacharunderscore}{\kern0pt}sE}\ \isavar{{\isasymDelta}}\ \isavar{y}\ \isavar{X}{\isasymrbrakk}\ {\isasymLongrightarrow}\ \isaconst{rim{\isacharunderscore}{\kern0pt}sEE}\ \isavar{{\isasymDelta}}\ \isavar{w}\ \isaconst{gmsRefl}\ {\isacharparenleft}{\kern0pt}\isaconst{gmsId}\ \isavar{X}\ \isavar{x}\ \isavar{y}{\isacharparenright}{\kern0pt}}%
}%
\SNIP{Hybrids-Paper-Statements:thm:rim-s-var-0}{%
\isakeywordONE{thm}\isamarkupfalse%
\ rim{\isacharunderscore}{\kern0pt}s{\isacharunderscore}{\kern0pt}var%
\isanewline%
}%
\SNIP{Hybrids-Paper-Statements:thm:rim-s-var-1}{%
\isa{{\isasymlbrakk}\isaconst{rim{\isacharunderscore}{\kern0pt}sC}\ \isavar{{\isasymDelta}}{\isacharsemicolon}{\kern0pt}\ \isaconst{rim{\isacharunderscore}{\kern0pt}sT}\ \isavar{{\isasymDelta}}\ \isavar{X}{\isasymrbrakk}\ {\isasymLongrightarrow}\ \isaconst{rim{\isacharunderscore}{\kern0pt}sE}\ {\isacharparenleft}{\kern0pt}\isavar{X}\ {\isacharhash}{\kern0pt}\ \isavar{{\isasymDelta}}{\isacharparenright}{\kern0pt}\ {\isacharparenleft}{\kern0pt}\isaconst{gmsV}\ {\isadigit{0}}{\isacharparenright}{\kern0pt}\ {\isacharparenleft}{\kern0pt}\isaconst{gms{\isacharunderscore}{\kern0pt}subT}\ {\isacharparenleft}{\kern0pt}{\isasymlambda}\isabound{j}{\isachardot}{\kern0pt}\ \isaconst{gmsV}\ {\isacharparenleft}{\kern0pt}\isaconst{Suc}\ \isabound{j}{\isacharparenright}{\kern0pt}{\isacharparenright}{\kern0pt}\ \isavar{X}{\isacharparenright}{\kern0pt}}%
}%
\SNIP{Hybrids-Paper-Statements:thm:rim-s-wkE-0}{%
\isakeywordONE{thm}\isamarkupfalse%
\ rim{\isacharunderscore}{\kern0pt}s{\isacharunderscore}{\kern0pt}wkE%
\isanewline%
}%
\SNIP{Hybrids-Paper-Statements:thm:rim-s-wkE-1}{%
\isa{{\isasymlbrakk}\isaconst{rim{\isacharunderscore}{\kern0pt}sE}\ \isavar{{\isasymDelta}}\ \isavar{x}\ \isavar{X}{\isacharsemicolon}{\kern0pt}\ \isaconst{rim{\isacharunderscore}{\kern0pt}sT}\ \isavar{{\isasymDelta}}\ \isavar{Y}{\isasymrbrakk}\ {\isasymLongrightarrow}\ \isaconst{rim{\isacharunderscore}{\kern0pt}sE}\ {\isacharparenleft}{\kern0pt}\isavar{Y}\ {\isacharhash}{\kern0pt}\ \isavar{{\isasymDelta}}{\isacharparenright}{\kern0pt}\ {\isacharparenleft}{\kern0pt}\isaconst{gms{\isacharunderscore}{\kern0pt}subO}\ {\isacharparenleft}{\kern0pt}{\isasymlambda}\isabound{j}{\isachardot}{\kern0pt}\ \isaconst{gmsV}\ {\isacharparenleft}{\kern0pt}\isaconst{Suc}\ \isabound{j}{\isacharparenright}{\kern0pt}{\isacharparenright}{\kern0pt}\ \isavar{x}{\isacharparenright}{\kern0pt}\ {\isacharparenleft}{\kern0pt}\isaconst{gms{\isacharunderscore}{\kern0pt}subT}\ {\isacharparenleft}{\kern0pt}{\isasymlambda}\isabound{j}{\isachardot}{\kern0pt}\ \isaconst{gmsV}\ {\isacharparenleft}{\kern0pt}\isaconst{Suc}\ \isabound{j}{\isacharparenright}{\kern0pt}{\isacharparenright}{\kern0pt}\ \isavar{X}{\isacharparenright}{\kern0pt}}%
}%
\SNIP{Hybrids-Paper-Statements:thm:rim-s-wkEE-0}{%
\isakeywordONE{thm}\isamarkupfalse%
\ rim{\isacharunderscore}{\kern0pt}s{\isacharunderscore}{\kern0pt}wkEE%
\isanewline%
}%
\SNIP{Hybrids-Paper-Statements:thm:rim-s-wkEE-1}{%
\isa{{\isasymlbrakk}\isaconst{rim{\isacharunderscore}{\kern0pt}sEE}\ \isavar{{\isasymDelta}}\ \isavar{x}\ \isavar{y}\ \isavar{X}{\isacharsemicolon}{\kern0pt}\ \isaconst{rim{\isacharunderscore}{\kern0pt}sT}\ \isavar{{\isasymDelta}}\ \isavar{Y}{\isasymrbrakk}\ {\isasymLongrightarrow}\ \isaconst{rim{\isacharunderscore}{\kern0pt}sEE}\ {\isacharparenleft}{\kern0pt}\isavar{Y}\ {\isacharhash}{\kern0pt}\ \isavar{{\isasymDelta}}{\isacharparenright}{\kern0pt}\ {\isacharparenleft}{\kern0pt}\isaconst{gms{\isacharunderscore}{\kern0pt}subO}\ {\isacharparenleft}{\kern0pt}{\isasymlambda}\isabound{j}{\isachardot}{\kern0pt}\ \isaconst{gmsV}\ {\isacharparenleft}{\kern0pt}\isaconst{Suc}\ \isabound{j}{\isacharparenright}{\kern0pt}{\isacharparenright}{\kern0pt}\ \isavar{x}{\isacharparenright}{\kern0pt}\ {\isacharparenleft}{\kern0pt}\isaconst{gms{\isacharunderscore}{\kern0pt}subO}\ {\isacharparenleft}{\kern0pt}{\isasymlambda}\isabound{j}{\isachardot}{\kern0pt}\ \isaconst{gmsV}\ {\isacharparenleft}{\kern0pt}\isaconst{Suc}\ \isabound{j}{\isacharparenright}{\kern0pt}{\isacharparenright}{\kern0pt}\ \isavar{y}{\isacharparenright}{\kern0pt}\ {\isacharparenleft}{\kern0pt}\isaconst{gms{\isacharunderscore}{\kern0pt}subT}\ {\isacharparenleft}{\kern0pt}{\isasymlambda}\isabound{j}{\isachardot}{\kern0pt}\ \isaconst{gmsV}\ {\isacharparenleft}{\kern0pt}\isaconst{Suc}\ \isabound{j}{\isacharparenright}{\kern0pt}{\isacharparenright}{\kern0pt}\ \isavar{X}{\isacharparenright}{\kern0pt}}%
}%
\SNIP{Hybrids-Paper-Statements:thm:rim-s-wkTE-0}{%
\isakeywordONE{thm}\isamarkupfalse%
\ rim{\isacharunderscore}{\kern0pt}s{\isacharunderscore}{\kern0pt}wkTE%
\isanewline%
}%
\SNIP{Hybrids-Paper-Statements:thm:rim-s-wkTE-1}{%
\isa{{\isasymlbrakk}\isaconst{rim{\isacharunderscore}{\kern0pt}sTE}\ \isavar{{\isasymDelta}}\ \isavar{X}\ \isavar{X{\isacharprime}{\kern0pt}}{\isacharsemicolon}{\kern0pt}\ \isaconst{rim{\isacharunderscore}{\kern0pt}sT}\ \isavar{{\isasymDelta}}\ \isavar{Y}{\isasymrbrakk}\ {\isasymLongrightarrow}\ \isaconst{rim{\isacharunderscore}{\kern0pt}sTE}\ {\isacharparenleft}{\kern0pt}\isavar{Y}\ {\isacharhash}{\kern0pt}\ \isavar{{\isasymDelta}}{\isacharparenright}{\kern0pt}\ {\isacharparenleft}{\kern0pt}\isaconst{gms{\isacharunderscore}{\kern0pt}subT}\ {\isacharparenleft}{\kern0pt}{\isasymlambda}\isabound{j}{\isachardot}{\kern0pt}\ \isaconst{gmsV}\ {\isacharparenleft}{\kern0pt}\isaconst{Suc}\ \isabound{j}{\isacharparenright}{\kern0pt}{\isacharparenright}{\kern0pt}\ \isavar{X}{\isacharparenright}{\kern0pt}\ {\isacharparenleft}{\kern0pt}\isaconst{gms{\isacharunderscore}{\kern0pt}subT}\ {\isacharparenleft}{\kern0pt}{\isasymlambda}\isabound{j}{\isachardot}{\kern0pt}\ \isaconst{gmsV}\ {\isacharparenleft}{\kern0pt}\isaconst{Suc}\ \isabound{j}{\isacharparenright}{\kern0pt}{\isacharparenright}{\kern0pt}\ \isavar{X{\isacharprime}{\kern0pt}}{\isacharparenright}{\kern0pt}}%
}%
\SNIP{Hybrids-Paper-Statements:thm:rim-s-zeroI-0}{%
\isakeywordONE{thm}\isamarkupfalse%
\ rim{\isacharunderscore}{\kern0pt}s{\isacharunderscore}{\kern0pt}zeroI%
\isanewline%
}%
\SNIP{Hybrids-Paper-Statements:thm:rim-s-zeroI-1}{%
\isa{{\isasymlbrakk}\isaconst{rim{\isacharunderscore}{\kern0pt}sC}\ \isavar{{\isasymDelta}}{\isacharsemicolon}{\kern0pt}\ \isaconst{rim{\isacharunderscore}{\kern0pt}sT}\ \isavar{{\isasymDelta}}\ \isaconst{gmsNat}{\isasymrbrakk}\ {\isasymLongrightarrow}\ \isaconst{rim{\isacharunderscore}{\kern0pt}sE}\ \isavar{{\isasymDelta}}\ \isaconst{gmsZero}\ \isaconst{gmsNat}}%
}%
\SNIP{Hybrids-Paper-Statements:thm:rim-sat-0}{%
\isakeywordONE{thm}\isamarkupfalse%
\ rim{\isacharunderscore}{\kern0pt}sat%
\isanewline%
}%
\SNIP{Hybrids-Paper-Statements:thm:rim-sat-1}{%
\isa{{\isasymlbrakk}\isaconst{rim{\isacharunderscore}{\kern0pt}KT}\ \isavar{{\isasymDelta}}\ \isavar{X}{\isacharsemicolon}{\kern0pt}\ \isaconst{rim{\isacharunderscore}{\kern0pt}Rel}\ \isavar{{\isasymTheta}}\ \isavar{{\isasymDelta}}\ \isavar{{\isasymtau}}\ \isavar{{\isasymrho}}\ \isavar{{\isasymtau}}\ \isavar{{\isasymrho}}{\isacharsemicolon}{\kern0pt}\ \isavar{{\isasymTheta}}\ {\isasymturnstile}\ \isaconst{rga{\isachardot}{\kern0pt}dfJn}\ \isavar{y}\ \isavar{z}{\isacharsemicolon}{\kern0pt}\ \isavar{{\isasymTheta}}\ {\isasymturnstile}\ \isaconst{rga{\isachardot}{\kern0pt}dfJn}\ \isavar{y{\isacharprime}{\kern0pt}}\ \isavar{z{\isacharprime}{\kern0pt}}{\isacharsemicolon}{\kern0pt}\ \isavar{{\isasymTheta}}\ {\isasymturnstile}\ \isaconst{rim{\isacharunderscore}{\kern0pt}per}\ \isafree{imp}\ \isavar{X}\ \isavar{{\isasymtau}}\ \isavar{{\isasymrho}}\ \isavar{z}\ \isavar{z{\isacharprime}{\kern0pt}}{\isacharsemicolon}{\kern0pt}\ \isavar{{\isasymTheta}}\ {\isasymturnstile}\ \isavar{y}\ \isactrlbold N{\isacharsemicolon}{\kern0pt}\ \isavar{{\isasymTheta}}\ {\isasymturnstile}\ \isavar{y{\isacharprime}{\kern0pt}}\ \isactrlbold N{\isacharsemicolon}{\kern0pt}\ \isavar{{\isasymTheta}}\ {\isasymturnstile}\ \isavar{z}\ \isactrlbold N{\isacharsemicolon}{\kern0pt}\ \isavar{{\isasymTheta}}\ {\isasymturnstile}\ \isavar{z{\isacharprime}{\kern0pt}}\ \isactrlbold N{\isasymrbrakk}\ {\isasymLongrightarrow}\ \isavar{{\isasymTheta}}\ {\isasymturnstile}\ \isaconst{rim{\isacharunderscore}{\kern0pt}per}\ \isafree{imp}\ \isavar{X}\ \isavar{{\isasymtau}}\ \isavar{{\isasymrho}}\ \isavar{y}\ \isavar{y{\isacharprime}{\kern0pt}}}%
}%
\SNIP{Hybrids-Paper-Statements:thm:rim-sig-repair-0}{%
\isakeywordONE{thm}\isamarkupfalse%
\ rim{\isacharunderscore}{\kern0pt}sig{\isacharunderscore}{\kern0pt}repair%
\isanewline%
}%
\SNIP{Hybrids-Paper-Statements:thm:rim-sig-repair-1}{%
\isa{{\isasymlbrakk}\isaconst{rim{\isacharunderscore}{\kern0pt}KT}\ \isavar{{\isasymDelta}}\ \isavar{A}{\isacharsemicolon}{\kern0pt}\ \isaconst{rim{\isacharunderscore}{\kern0pt}KT}\ {\isacharparenleft}{\kern0pt}\isavar{A}\ {\isacharhash}{\kern0pt}\ \isavar{{\isasymDelta}}{\isacharparenright}{\kern0pt}\ \isavar{B}{\isacharsemicolon}{\kern0pt}\ \isaconst{rim{\isacharunderscore}{\kern0pt}Rel}\ \isavar{{\isasymTheta}}\ \isavar{{\isasymDelta}}\ \isavar{{\isasymtau}}\ \isavar{{\isasymrho}}\ \isavar{{\isasymtau}}\ \isavar{{\isasymrho}}{\isacharsemicolon}{\kern0pt}\ \isavar{{\isasymTheta}}\ {\isasymturnstile}\ \isaconst{rim{\isacharunderscore}{\kern0pt}per}\ \isafree{imp}\ {\isacharparenleft}{\kern0pt}\isaconst{gmsSig}\ \isavar{A}\ \isavar{B}{\isacharparenright}{\kern0pt}\ \isavar{{\isasymtau}}\ \isavar{{\isasymrho}}\ \isavar{w}\ \isavar{w{\isacharprime}{\kern0pt}}{\isacharsemicolon}{\kern0pt}\ \isavar{{\isasymTheta}}\ {\isasymturnstile}\ \isavar{w}\ \isactrlbold N{\isacharsemicolon}{\kern0pt}\ \isavar{{\isasymTheta}}\ {\isasymturnstile}\ \isavar{w{\isacharprime}{\kern0pt}}\ \isactrlbold N{\isasymrbrakk}\ {\isasymLongrightarrow}\ \isavar{{\isasymTheta}}\ {\isasymturnstile}\ \isaconst{rim{\isacharunderscore}{\kern0pt}per}\ \isafree{imp}\ {\isacharparenleft}{\kern0pt}\isaconst{gmsSig}\ \isavar{A}\ \isavar{B}{\isacharparenright}{\kern0pt}\ \isavar{{\isasymtau}}\ \isavar{{\isasymrho}}\ {\isacharparenleft}{\kern0pt}\isaconst{rga{\isachardot}{\kern0pt}cmApp}\ {\isacharparenleft}{\kern0pt}\isaconst{rga{\isachardot}{\kern0pt}cmApp}\ \isaconst{rga{\isachardot}{\kern0pt}gmkPr}\ {\isacharparenleft}{\kern0pt}\isaconst{rga{\isachardot}{\kern0pt}dfP{\isadigit{0}}}\ \isavar{w}{\isacharparenright}{\kern0pt}{\isacharparenright}{\kern0pt}\ {\isacharparenleft}{\kern0pt}\isaconst{rga{\isachardot}{\kern0pt}dfP{\isadigit{1}}}\ \isavar{w}{\isacharparenright}{\kern0pt}{\isacharparenright}{\kern0pt}\ \isavar{w{\isacharprime}{\kern0pt}}}%
}%
\SNIP{Hybrids-Paper-Statements:thm:rim-tgt-holds-0}{%
\isakeywordONE{thm}\isamarkupfalse%
\ rim{\isacharunderscore}{\kern0pt}tgt{\isacharunderscore}{\kern0pt}holds%
\isanewline%
}%
\SNIP{Hybrids-Paper-Statements:thm:rim-tgt-holds-1}{%
\isa{\isaconst{gms{\isacharunderscore}{\kern0pt}tgt}\ \isaconst{rim{\isacharunderscore}{\kern0pt}sC}\ \isaconst{rim{\isacharunderscore}{\kern0pt}sT}\ \isaconst{rim{\isacharunderscore}{\kern0pt}sTE}\ \isaconst{rim{\isacharunderscore}{\kern0pt}sE}\ \isaconst{rim{\isacharunderscore}{\kern0pt}sEE}\ {\isacharparenleft}{\kern0pt}{\isacharhash}{\kern0pt}{\isacharparenright}{\kern0pt}\ {\isacharbrackleft}{\kern0pt}{\isacharbrackright}{\kern0pt}\ \isaconst{gms{\isacharunderscore}{\kern0pt}subT}\ \isaconst{gms{\isacharunderscore}{\kern0pt}subO}\ \isaconst{gmsV}}%
}%
\SNIP{Hybrids-Paper-Statements:thm:rim-val0-refl-0}{%
\isakeywordONE{thm}\isamarkupfalse%
\ rim{\isacharunderscore}{\kern0pt}val{\isadigit{0}}{\isacharunderscore}{\kern0pt}refl%
\isanewline%
}%
\SNIP{Hybrids-Paper-Statements:thm:rim-val0-refl-1}{%
\isa{\isavar{{\isasymTheta}}\ {\isasymturnstile}\ \isaconst{rga{\isachardot}{\kern0pt}cmVal}\ {\isacharparenleft}{\kern0pt}\isaconst{rga{\isachardot}{\kern0pt}gmkC}\ \isaconst{gmsRefl}\ \isavar{{\isasymrho}}{\isacharparenright}{\kern0pt}\ \isactrlbold {\isadigit{0}}}%
}%
\SNIP{Hybrids-Paper-Statements:thm:rim-xallG-holds-0}{%
\isakeywordONE{thm}\isamarkupfalse%
\ rim{\isacharunderscore}{\kern0pt}xallG{\isacharunderscore}{\kern0pt}holds%
\isanewline%
}%
\SNIP{Hybrids-Paper-Statements:thm:rim-xallG-holds-1}{%
\isa{{\isacharparenleft}{\kern0pt}{\isasymAnd}\isabound{A}{\isachardot}{\kern0pt}\ \isavar{jA}\ \isabound{A}\ {\isasymLongrightarrow}\ \isafree{adm}\ {\isacharparenleft}{\kern0pt}\isaconst{gms{\isacharunderscore}{\kern0pt}erT}\ \isabound{A}{\isacharparenright}{\kern0pt}{\isacharparenright}{\kern0pt}\ {\isasymLongrightarrow}\ \isaconst{gms{\isacharunderscore}{\kern0pt}xallG}\ \isaconst{rim{\isacharunderscore}{\kern0pt}sC}\ \isaconst{rim{\isacharunderscore}{\kern0pt}sT}\ \isaconst{rim{\isacharunderscore}{\kern0pt}sTE}\ \isaconst{rim{\isacharunderscore}{\kern0pt}sE}\ \isaconst{rim{\isacharunderscore}{\kern0pt}sEE}\ {\isacharparenleft}{\kern0pt}{\isacharhash}{\kern0pt}{\isacharparenright}{\kern0pt}\ {\isacharbrackleft}{\kern0pt}{\isacharbrackright}{\kern0pt}\ \isaconst{gms{\isacharunderscore}{\kern0pt}subT}\ \isaconst{gms{\isacharunderscore}{\kern0pt}subO}\ \isaconst{gmsV}\ \isaconst{gml{\isacharunderscore}{\kern0pt}subT}\ \isaconst{gml{\isacharunderscore}{\kern0pt}subO}\ \isaconst{gmlV}\ \isaconst{gml{\isacharunderscore}{\kern0pt}liftT}\ \isaconst{gml{\isacharunderscore}{\kern0pt}liftO}\ \isaconst{gml{\isacharunderscore}{\kern0pt}instT}\ \isaconst{gml{\isacharunderscore}{\kern0pt}instO}\ \isaconst{gml{\isacharunderscore}{\kern0pt}inst{\isadigit{2}}O}\ \isaconst{gms{\isacharunderscore}{\kern0pt}erT}\ \isaconst{gms{\isacharunderscore}{\kern0pt}erO}\ \isaconst{gmlPi}\ \isaconst{gmlLam}\ \isaconst{gmlApp}\ \isaconst{gmsPi}\ \isaconst{gmsLam}\ \isaconst{gmsApp}\ \isafree{adm}\ \isavar{jA}\ \isaconst{gmlSig}\ \isaconst{gmlPair}\ \isaconst{gmlSpl}\ \isaconst{gml{\isacharunderscore}{\kern0pt}mPair}\ \isaconst{gmsSig}\ \isaconst{gmsPair}\ \isaconst{gmsE}\ \isaconst{gmlPlus}\ \isaconst{gmlInl}\ \isaconst{gmlInr}\ \isaconst{gmlCase}\ \isaconst{gml{\isacharunderscore}{\kern0pt}mInl}\ \isaconst{gml{\isacharunderscore}{\kern0pt}mInr}\ \isaconst{gmsPlus}\ \isaconst{gmsInl}\ \isaconst{gmsInr}\ \isaconst{gmsD}\ \isaconst{gmlId}\ \isaconst{gmlRefl}\ \isaconst{gmsId}\ \isaconst{gmsRefl}\ \isaconst{gmlFin}\ \isaconst{gmlFinEl}\ \isaconst{gmlFinRec}\ \isaconst{gmsFin}\ \isaconst{gmsFinEl}\ \isaconst{gmsFinRec}\ \isaconst{gmlNat}\ \isaconst{gmlZero}\ \isaconst{gmlSuc}\ \isaconst{gmlRec}\ \isaconst{gml{\isacharunderscore}{\kern0pt}mSuc}\ \isaconst{gmsNat}\ \isaconst{gmsZero}\ \isaconst{gmsSuc}\ \isaconst{gmsRec}}%
}%
\SNIP{Hybrids-Paper-Statements:thm:rim-xfin-holds-0}{%
\isakeywordONE{thm}\isamarkupfalse%
\ rim{\isacharunderscore}{\kern0pt}xfin{\isacharunderscore}{\kern0pt}holds%
\isanewline%
}%
\SNIP{Hybrids-Paper-Statements:thm:rim-xfin-holds-1}{%
\isa{\isaconst{gms{\isacharunderscore}{\kern0pt}xfin}\ \isaconst{rim{\isacharunderscore}{\kern0pt}sC}\ \isaconst{rim{\isacharunderscore}{\kern0pt}sT}\ \isaconst{rim{\isacharunderscore}{\kern0pt}sTE}\ \isaconst{rim{\isacharunderscore}{\kern0pt}sE}\ \isaconst{rim{\isacharunderscore}{\kern0pt}sEE}\ {\isacharparenleft}{\kern0pt}{\isacharhash}{\kern0pt}{\isacharparenright}{\kern0pt}\ {\isacharbrackleft}{\kern0pt}{\isacharbrackright}{\kern0pt}\ \isaconst{gms{\isacharunderscore}{\kern0pt}subT}\ \isaconst{gms{\isacharunderscore}{\kern0pt}subO}\ \isaconst{gmsV}\ \isaconst{gml{\isacharunderscore}{\kern0pt}subT}\ \isaconst{gml{\isacharunderscore}{\kern0pt}subO}\ \isaconst{gmlV}\ \isaconst{gml{\isacharunderscore}{\kern0pt}liftT}\ \isaconst{gml{\isacharunderscore}{\kern0pt}liftO}\ \isaconst{gml{\isacharunderscore}{\kern0pt}instT}\ \isaconst{gml{\isacharunderscore}{\kern0pt}instO}\ \isaconst{gml{\isacharunderscore}{\kern0pt}inst{\isadigit{2}}O}\ \isaconst{gms{\isacharunderscore}{\kern0pt}erT}\ \isaconst{gms{\isacharunderscore}{\kern0pt}erO}\ \isaconst{gmlFin}\ \isaconst{gmlFinEl}\ \isaconst{gmlFinRec}\ \isaconst{gmsFin}\ \isaconst{gmsFinEl}\ \isaconst{gmsFinRec}}%
}%
\SNIP{Hybrids-Paper-Statements:thm:rim-xid-holds-0}{%
\isakeywordONE{thm}\isamarkupfalse%
\ rim{\isacharunderscore}{\kern0pt}xid{\isacharunderscore}{\kern0pt}holds%
\isanewline%
}%
\SNIP{Hybrids-Paper-Statements:thm:rim-xid-holds-1}{%
\isa{\isaconst{gms{\isacharunderscore}{\kern0pt}xid}\ \isaconst{rim{\isacharunderscore}{\kern0pt}sC}\ \isaconst{rim{\isacharunderscore}{\kern0pt}sT}\ \isaconst{rim{\isacharunderscore}{\kern0pt}sTE}\ \isaconst{rim{\isacharunderscore}{\kern0pt}sE}\ \isaconst{rim{\isacharunderscore}{\kern0pt}sEE}\ {\isacharparenleft}{\kern0pt}{\isacharhash}{\kern0pt}{\isacharparenright}{\kern0pt}\ {\isacharbrackleft}{\kern0pt}{\isacharbrackright}{\kern0pt}\ \isaconst{gms{\isacharunderscore}{\kern0pt}subT}\ \isaconst{gms{\isacharunderscore}{\kern0pt}subO}\ \isaconst{gmsV}\ \isaconst{gml{\isacharunderscore}{\kern0pt}subT}\ \isaconst{gml{\isacharunderscore}{\kern0pt}subO}\ \isaconst{gmlV}\ \isaconst{gml{\isacharunderscore}{\kern0pt}liftT}\ \isaconst{gml{\isacharunderscore}{\kern0pt}liftO}\ \isaconst{gml{\isacharunderscore}{\kern0pt}instT}\ \isaconst{gml{\isacharunderscore}{\kern0pt}instO}\ \isaconst{gml{\isacharunderscore}{\kern0pt}inst{\isadigit{2}}O}\ \isaconst{gms{\isacharunderscore}{\kern0pt}erT}\ \isaconst{gms{\isacharunderscore}{\kern0pt}erO}\ \isaconst{gmlId}\ \isaconst{gmlRefl}\ \isaconst{gmsId}\ \isaconst{gmsRefl}}%
}%
\SNIP{Hybrids-Paper-Statements:thm:rim-xnat-holds-0}{%
\isakeywordONE{thm}\isamarkupfalse%
\ rim{\isacharunderscore}{\kern0pt}xnat{\isacharunderscore}{\kern0pt}holds%
\isanewline%
}%
\SNIP{Hybrids-Paper-Statements:thm:rim-xnat-holds-1}{%
\isa{\isaconst{gms{\isacharunderscore}{\kern0pt}xnat}\ \isaconst{rim{\isacharunderscore}{\kern0pt}sC}\ \isaconst{rim{\isacharunderscore}{\kern0pt}sT}\ \isaconst{rim{\isacharunderscore}{\kern0pt}sTE}\ \isaconst{rim{\isacharunderscore}{\kern0pt}sE}\ \isaconst{rim{\isacharunderscore}{\kern0pt}sEE}\ {\isacharparenleft}{\kern0pt}{\isacharhash}{\kern0pt}{\isacharparenright}{\kern0pt}\ {\isacharbrackleft}{\kern0pt}{\isacharbrackright}{\kern0pt}\ \isaconst{gms{\isacharunderscore}{\kern0pt}subT}\ \isaconst{gms{\isacharunderscore}{\kern0pt}subO}\ \isaconst{gmsV}\ \isaconst{gml{\isacharunderscore}{\kern0pt}subT}\ \isaconst{gml{\isacharunderscore}{\kern0pt}subO}\ \isaconst{gmlV}\ \isaconst{gml{\isacharunderscore}{\kern0pt}liftT}\ \isaconst{gml{\isacharunderscore}{\kern0pt}liftO}\ \isaconst{gml{\isacharunderscore}{\kern0pt}instT}\ \isaconst{gml{\isacharunderscore}{\kern0pt}instO}\ \isaconst{gml{\isacharunderscore}{\kern0pt}inst{\isadigit{2}}O}\ \isaconst{gms{\isacharunderscore}{\kern0pt}erT}\ \isaconst{gms{\isacharunderscore}{\kern0pt}erO}\ \isaconst{gmlNat}\ \isaconst{gmlZero}\ \isaconst{gmlSuc}\ \isaconst{gmlRec}\ \isaconst{gml{\isacharunderscore}{\kern0pt}mSuc}\ \isaconst{gmsNat}\ \isaconst{gmsZero}\ \isaconst{gmsSuc}\ \isaconst{gmsRec}}%
}%
\SNIP{Hybrids-Paper-Statements:thm:rim-xpiG-holds-0}{%
\isakeywordONE{thm}\isamarkupfalse%
\ rim{\isacharunderscore}{\kern0pt}xpiG{\isacharunderscore}{\kern0pt}holds%
\isanewline%
}%
\SNIP{Hybrids-Paper-Statements:thm:rim-xpiG-holds-1}{%
\isa{{\isacharparenleft}{\kern0pt}{\isasymAnd}\isabound{A}{\isachardot}{\kern0pt}\ \isavar{jAdm}\ \isabound{A}\ {\isasymLongrightarrow}\ \isafree{adm}\ {\isacharparenleft}{\kern0pt}\isaconst{gms{\isacharunderscore}{\kern0pt}erT}\ \isabound{A}{\isacharparenright}{\kern0pt}{\isacharparenright}{\kern0pt}\ {\isasymLongrightarrow}\ \isaconst{gms{\isacharunderscore}{\kern0pt}xpiG}\ \isaconst{rim{\isacharunderscore}{\kern0pt}sC}\ \isaconst{rim{\isacharunderscore}{\kern0pt}sT}\ \isaconst{rim{\isacharunderscore}{\kern0pt}sTE}\ \isaconst{rim{\isacharunderscore}{\kern0pt}sE}\ \isaconst{rim{\isacharunderscore}{\kern0pt}sEE}\ {\isacharparenleft}{\kern0pt}{\isacharhash}{\kern0pt}{\isacharparenright}{\kern0pt}\ {\isacharbrackleft}{\kern0pt}{\isacharbrackright}{\kern0pt}\ \isaconst{gms{\isacharunderscore}{\kern0pt}subT}\ \isaconst{gms{\isacharunderscore}{\kern0pt}subO}\ \isaconst{gmsV}\ \isaconst{gml{\isacharunderscore}{\kern0pt}subT}\ \isaconst{gml{\isacharunderscore}{\kern0pt}subO}\ \isaconst{gmlV}\ \isaconst{gml{\isacharunderscore}{\kern0pt}liftT}\ \isaconst{gml{\isacharunderscore}{\kern0pt}liftO}\ \isaconst{gml{\isacharunderscore}{\kern0pt}instT}\ \isaconst{gml{\isacharunderscore}{\kern0pt}instO}\ \isaconst{gml{\isacharunderscore}{\kern0pt}inst{\isadigit{2}}O}\ \isaconst{gms{\isacharunderscore}{\kern0pt}erT}\ \isaconst{gms{\isacharunderscore}{\kern0pt}erO}\ \isaconst{gmlPi}\ \isaconst{gmlLam}\ \isaconst{gmlApp}\ \isaconst{gmsPi}\ \isaconst{gmsLam}\ \isaconst{gmsApp}\ \isafree{adm}\ \isavar{jAdm}}%
}%
\SNIP{Hybrids-Paper-Statements:thm:rim-xpl-holds-0}{%
\isakeywordONE{thm}\isamarkupfalse%
\ rim{\isacharunderscore}{\kern0pt}xpl{\isacharunderscore}{\kern0pt}holds%
\isanewline%
}%
\SNIP{Hybrids-Paper-Statements:thm:rim-xpl-holds-1}{%
\isa{\isaconst{gms{\isacharunderscore}{\kern0pt}xpl}\ \isaconst{rim{\isacharunderscore}{\kern0pt}sC}\ \isaconst{rim{\isacharunderscore}{\kern0pt}sT}\ \isaconst{rim{\isacharunderscore}{\kern0pt}sTE}\ \isaconst{rim{\isacharunderscore}{\kern0pt}sE}\ \isaconst{rim{\isacharunderscore}{\kern0pt}sEE}\ {\isacharparenleft}{\kern0pt}{\isacharhash}{\kern0pt}{\isacharparenright}{\kern0pt}\ {\isacharbrackleft}{\kern0pt}{\isacharbrackright}{\kern0pt}\ \isaconst{gms{\isacharunderscore}{\kern0pt}subT}\ \isaconst{gms{\isacharunderscore}{\kern0pt}subO}\ \isaconst{gmsV}\ \isaconst{gml{\isacharunderscore}{\kern0pt}subT}\ \isaconst{gml{\isacharunderscore}{\kern0pt}subO}\ \isaconst{gmlV}\ \isaconst{gml{\isacharunderscore}{\kern0pt}liftT}\ \isaconst{gml{\isacharunderscore}{\kern0pt}liftO}\ \isaconst{gml{\isacharunderscore}{\kern0pt}instT}\ \isaconst{gml{\isacharunderscore}{\kern0pt}instO}\ \isaconst{gml{\isacharunderscore}{\kern0pt}inst{\isadigit{2}}O}\ \isaconst{gms{\isacharunderscore}{\kern0pt}erT}\ \isaconst{gms{\isacharunderscore}{\kern0pt}erO}\ \isaconst{gmlPlus}\ \isaconst{gmlInl}\ \isaconst{gmlInr}\ \isaconst{gmlCase}\ \isaconst{gml{\isacharunderscore}{\kern0pt}mInl}\ \isaconst{gml{\isacharunderscore}{\kern0pt}mInr}\ \isaconst{gmsPlus}\ \isaconst{gmsInl}\ \isaconst{gmsInr}\ \isaconst{gmsD}}%
}%
\SNIP{Hybrids-Paper-Statements:thm:rim-xsg-holds-0}{%
\isakeywordONE{thm}\isamarkupfalse%
\ rim{\isacharunderscore}{\kern0pt}xsg{\isacharunderscore}{\kern0pt}holds%
\isanewline%
}%
\SNIP{Hybrids-Paper-Statements:thm:rim-xsg-holds-1}{%
\isa{\isaconst{gms{\isacharunderscore}{\kern0pt}xsg}\ \isaconst{rim{\isacharunderscore}{\kern0pt}sC}\ \isaconst{rim{\isacharunderscore}{\kern0pt}sT}\ \isaconst{rim{\isacharunderscore}{\kern0pt}sTE}\ \isaconst{rim{\isacharunderscore}{\kern0pt}sE}\ \isaconst{rim{\isacharunderscore}{\kern0pt}sEE}\ {\isacharparenleft}{\kern0pt}{\isacharhash}{\kern0pt}{\isacharparenright}{\kern0pt}\ {\isacharbrackleft}{\kern0pt}{\isacharbrackright}{\kern0pt}\ \isaconst{gms{\isacharunderscore}{\kern0pt}subT}\ \isaconst{gms{\isacharunderscore}{\kern0pt}subO}\ \isaconst{gmsV}\ \isaconst{gml{\isacharunderscore}{\kern0pt}subT}\ \isaconst{gml{\isacharunderscore}{\kern0pt}subO}\ \isaconst{gmlV}\ \isaconst{gml{\isacharunderscore}{\kern0pt}liftT}\ \isaconst{gml{\isacharunderscore}{\kern0pt}liftO}\ \isaconst{gml{\isacharunderscore}{\kern0pt}instT}\ \isaconst{gml{\isacharunderscore}{\kern0pt}instO}\ \isaconst{gml{\isacharunderscore}{\kern0pt}inst{\isadigit{2}}O}\ \isaconst{gms{\isacharunderscore}{\kern0pt}erT}\ \isaconst{gms{\isacharunderscore}{\kern0pt}erO}\ \isaconst{gmlSig}\ \isaconst{gmlPair}\ \isaconst{gmlSpl}\ \isaconst{gml{\isacharunderscore}{\kern0pt}mPair}\ \isaconst{gmsSig}\ \isaconst{gmsPair}\ \isaconst{gmsE}}%
}%
\SNIP{Hybrids-Paper-Statements:context:gcalc-sig-nind-0}{%
\isakeywordONE{context}\isamarkupfalse%
\ gcalc{\isacharunderscore}{\kern0pt}sig{\isacharunderscore}{\kern0pt}nind%
}%
\SNIP{Hybrids-Paper-Statements:thm:ir-nat-ind-sig-0}{%
\isakeywordONE{thm}\isamarkupfalse%
\ ir{\isacharunderscore}{\kern0pt}nat{\isacharunderscore}{\kern0pt}ind{\isacharunderscore}{\kern0pt}sig%
\isanewline%
}%
\SNIP{Hybrids-Paper-Statements:thm:ir-nat-ind-sig-1}{%
\isa{{\isasymlbrakk}\isavar{{\isasymGamma}}\ {\isasymturnstile}\ {\isacharbrackleft}{\kern0pt}\isavar{i}{\isasymZpinj}\isactrlbold {\isadigit{0}}{\isacharbrackright}{\kern0pt}\isavar{c}{\isacharsemicolon}{\kern0pt}\ \isaconst{trmVar}\ \isavar{i}\ \isactrlbold N\ {\isasymtriangleright}\ \isavar{c}\ {\isasymtriangleright}\ \isavar{{\isasymGamma}}\ {\isasymturnstile}\ {\isacharbrackleft}{\kern0pt}\isavar{i}{\isasymZpinj}\isactrlbold S\ \isaconst{trmVar}\ \isavar{i}{\isacharbrackright}{\kern0pt}\isavar{c}{\isacharsemicolon}{\kern0pt}\ \isavar{{\isasymGamma}}\ {\isasymturnstile}\ \isavar{a}\ \isactrlbold N{\isacharsemicolon}{\kern0pt}\ \isafree{W}\ \isavar{c}{\isacharsemicolon}{\kern0pt}\ {\isasymnot}\ \isaconst{free}\ \isavar{i}\ \isavar{{\isasymGamma}}{\isasymrbrakk}\ {\isasymLongrightarrow}\ \isavar{{\isasymGamma}}\ {\isasymturnstile}\ {\isacharbrackleft}{\kern0pt}\isavar{i}{\isasymZpinj}\isavar{a}{\isacharbrackright}{\kern0pt}\isavar{c}}%
}%
\SNIP{Hybrids-Paper-Statements:context:kur-fo+2-0}{%
\isakeywordONE{context}\isamarkupfalse%
\ kur{\isacharunderscore}{\kern0pt}fo%
}%
\SNIP{Hybrids-Paper-Statements:thm:zsx-tarski-0}{%
\isakeywordONE{thm}\isamarkupfalse%
\ zsx{\isacharunderscore}{\kern0pt}tarski%
\isanewline%
}%
\SNIP{Hybrids-Paper-Statements:thm:zsx-tarski-1}{%
\isa{{\isasymlbrakk}\isaconst{zf{\isacharunderscore}{\kern0pt}syntax{\isachardot}{\kern0pt}zz{\isacharunderscore}{\kern0pt}zwf}\ {\isasymlbrace}\isaconst{roNot}{\isasymrbrace}\ {\isasymlbrace}\isaconst{roOr}{\isasymrbrace}\ {\isasymlbrace}\isaconst{roEq}{\isasymrbrace}\ {\isadigit{1}}{\isadigit{0}}\ {\isadigit{1}}{\isadigit{1}}\ \isavar{{\isasymphi}}{\isacharsemicolon}{\kern0pt}\ \isaconst{fresh}\ {\isacharparenleft}{\kern0pt}\isaconst{length}\ \isavar{ts}{\isacharparenright}{\kern0pt}\ \isavar{{\isasymphi}}{\isacharsemicolon}{\kern0pt}\ \isaconst{wfcW}\ \isafree{W}\ \isavar{{\isasymGamma}}{\isacharsemicolon}{\kern0pt}\ \isavar{{\isasymGamma}}\ {\isasymturnstile}\ \isafree{sS}\ \isavar{e}{\isacharsemicolon}{\kern0pt}\ {\isasymAnd}\isabound{i}{\isachardot}{\kern0pt}\ \isabound{i}\ {\isacharless}{\kern0pt}\ \isaconst{length}\ \isavar{ts}\ {\isasymLongrightarrow}\ \isavar{{\isasymGamma}}\ {\isasymturnstile}\ \isafree{sEq}\ {\isacharparenleft}{\kern0pt}\isaconst{kfe{\isachardot}{\kern0pt}prj}\ {\isacharparenleft}{\kern0pt}\isactrlbold n\isabound{i}{\isacharparenright}{\kern0pt}\ \isavar{e}{\isacharparenright}{\kern0pt}\ {\isacharparenleft}{\kern0pt}\isavar{ts}\ {\isacharbang}{\kern0pt}\ \isabound{i}{\isacharparenright}{\kern0pt}{\isasymrbrakk}\ {\isasymLongrightarrow}\ \isaconst{zsx{\isacharunderscore}{\kern0pt}bic}\ \isavar{{\isasymGamma}}\ {\isacharparenleft}{\kern0pt}\isaconst{kst{\isachardot}{\kern0pt}zsx{\isacharunderscore}{\kern0pt}Sat}\ {\isacharparenleft}{\kern0pt}\isactrlbold n{\isasymlbrace}\isavar{{\isasymphi}}{\isasymrbrace}{\isacharparenright}{\kern0pt}\ \isavar{e}{\isacharparenright}{\kern0pt}\ {\isacharparenleft}{\kern0pt}\isaconst{gzms}\ \isavar{ts}\ {\isasymdownharpoonleft}\ \isaconst{gz{\isacharunderscore}{\kern0pt}tr}\ \isavar{{\isasymphi}}{\isacharparenright}{\kern0pt}}%
}%
\SNIP{Hybrids-Paper-Statements:thm:zsx-Sat-cong-bic-0}{%
\isakeywordONE{thm}\isamarkupfalse%
\ zsx{\isacharunderscore}{\kern0pt}Sat{\isacharunderscore}{\kern0pt}cong{\isacharunderscore}{\kern0pt}bic%
\isanewline%
}%
\SNIP{Hybrids-Paper-Statements:thm:zsx-Sat-cong-bic-1}{%
\isa{{\isasymlbrakk}\isavar{{\isasymGamma}}\ {\isasymturnstile}\ \isavar{a}\ \isactrlbold {\isacharequal}{\kern0pt}\ \isavar{b}{\isacharsemicolon}{\kern0pt}\ \isafree{W}\ \isavar{e}{\isasymrbrakk}\ {\isasymLongrightarrow}\ \isaconst{zsx{\isacharunderscore}{\kern0pt}bic}\ \isavar{{\isasymGamma}}\ {\isacharparenleft}{\kern0pt}\isaconst{kst{\isachardot}{\kern0pt}zsx{\isacharunderscore}{\kern0pt}Sat}\ \isavar{a}\ \isavar{e}{\isacharparenright}{\kern0pt}\ {\isacharparenleft}{\kern0pt}\isaconst{kst{\isachardot}{\kern0pt}zsx{\isacharunderscore}{\kern0pt}Sat}\ \isavar{b}\ \isavar{e}{\isacharparenright}{\kern0pt}}%
}%
\SNIP{Hybrids-Paper-Statements:thm:zsx-atom-case-0}{%
\isakeywordONE{thm}\isamarkupfalse%
\ zsx{\isacharunderscore}{\kern0pt}atom{\isacharunderscore}{\kern0pt}case%
\isanewline%
}%
\SNIP{Hybrids-Paper-Statements:thm:zsx-atom-case-1}{%
\isa{{\isasymlbrakk}\isaconst{wfcW}\ \isafree{W}\ \isavar{{\isasymGamma}}{\isacharsemicolon}{\kern0pt}\ \isavar{{\isasymGamma}}\ {\isasymturnstile}\ \isafree{sS}\ \isavar{e}{\isacharsemicolon}{\kern0pt}\ \isavar{p}\ {\isacharless}{\kern0pt}\ \isaconst{length}\ \isavar{ts}{\isacharsemicolon}{\kern0pt}\ \isavar{q}\ {\isacharless}{\kern0pt}\ \isaconst{length}\ \isavar{ts}{\isacharsemicolon}{\kern0pt}\ {\isasymAnd}\isabound{i}{\isachardot}{\kern0pt}\ \isabound{i}\ {\isacharless}{\kern0pt}\ \isaconst{length}\ \isavar{ts}\ {\isasymLongrightarrow}\ \isavar{{\isasymGamma}}\ {\isasymturnstile}\ \isafree{sEq}\ {\isacharparenleft}{\kern0pt}\isaconst{kfe{\isachardot}{\kern0pt}prj}\ {\isacharparenleft}{\kern0pt}\isactrlbold n\isabound{i}{\isacharparenright}{\kern0pt}\ \isavar{e}{\isacharparenright}{\kern0pt}\ {\isacharparenleft}{\kern0pt}\isavar{ts}\ {\isacharbang}{\kern0pt}\ \isabound{i}{\isacharparenright}{\kern0pt}{\isacharsemicolon}{\kern0pt}\ {\isasymAnd}\isabound{k}\ \isabound{t}\ \isabound{a}\ \isabound{b}{\isachardot}{\kern0pt}\ {\isacharbrackleft}{\kern0pt}\isabound{k}{\isasymZpinj}\isabound{t}{\isacharbrackright}{\kern0pt}\isavar{F}\ \isabound{a}\ \isabound{b}\ {\isacharequal}{\kern0pt}\ \isavar{F}\ {\isacharparenleft}{\kern0pt}{\isacharbrackleft}{\kern0pt}\isabound{k}{\isasymZpinj}\isabound{t}{\isacharbrackright}{\kern0pt}\isabound{a}{\isacharparenright}{\kern0pt}\ {\isacharparenleft}{\kern0pt}{\isacharbrackleft}{\kern0pt}\isabound{k}{\isasymZpinj}\isabound{t}{\isacharbrackright}{\kern0pt}\isabound{b}{\isacharparenright}{\kern0pt}{\isacharsemicolon}{\kern0pt}\ {\isasymAnd}\isabound{a}\ \isabound{b}{\isachardot}{\kern0pt}\ \isafree{W}\ {\isacharparenleft}{\kern0pt}\isavar{F}\ \isabound{a}\ \isabound{b}{\isacharparenright}{\kern0pt}\ {\isacharequal}{\kern0pt}\ {\isacharparenleft}{\kern0pt}\isafree{W}\ \isabound{a}\ {\isasymand}\ \isafree{W}\ \isabound{b}{\isacharparenright}{\kern0pt}{\isacharsemicolon}{\kern0pt}\ \isavar{{\isasymGamma}}\ {\isasymturnstile}\ \isactrlbold n{\isasymlbrace}\isavar{{\isasymphi}}{\isasymrbrace}\ \isactrlbold {\isacharequal}{\kern0pt}\ \isavar{c}{\isacharsemicolon}{\kern0pt}\ \isaconst{zsx{\isacharunderscore}{\kern0pt}bic}\ \isavar{{\isasymGamma}}\ {\isacharparenleft}{\kern0pt}\isaconst{zsx{\isacharunderscore}{\kern0pt}At}\ \isavar{c}\ \isavar{e}{\isacharparenright}{\kern0pt}\ {\isacharparenleft}{\kern0pt}\isavar{F}\ {\isacharparenleft}{\kern0pt}\isaconst{kfe{\isachardot}{\kern0pt}prj}\ {\isacharparenleft}{\kern0pt}\isaconst{rga{\isachardot}{\kern0pt}zsx{\isacharunderscore}{\kern0pt}ix}\ \isavar{c}{\isacharparenright}{\kern0pt}\ \isavar{e}{\isacharparenright}{\kern0pt}\ {\isacharparenleft}{\kern0pt}\isaconst{kfe{\isachardot}{\kern0pt}prj}\ {\isacharparenleft}{\kern0pt}\isaconst{rga{\isachardot}{\kern0pt}zsx{\isacharunderscore}{\kern0pt}jx}\ \isavar{c}{\isacharparenright}{\kern0pt}\ \isavar{e}{\isacharparenright}{\kern0pt}{\isacharparenright}{\kern0pt}{\isacharsemicolon}{\kern0pt}\ \isaconst{zsx{\isacharunderscore}{\kern0pt}bic}\ \isavar{{\isasymGamma}}\ {\isacharparenleft}{\kern0pt}\isaconst{kst{\isachardot}{\kern0pt}zsx{\isacharunderscore}{\kern0pt}Sat}\ \isavar{c}\ \isavar{e}{\isacharparenright}{\kern0pt}\ {\isacharparenleft}{\kern0pt}\isaconst{zsx{\isacharunderscore}{\kern0pt}At}\ \isavar{c}\ \isavar{e}{\isacharparenright}{\kern0pt}{\isacharsemicolon}{\kern0pt}\ \isavar{{\isasymGamma}}\ {\isasymturnstile}\ \isaconst{rga{\isachardot}{\kern0pt}zsx{\isacharunderscore}{\kern0pt}ix}\ \isavar{c}\ \isactrlbold {\isacharequal}{\kern0pt}\ \isactrlbold n\isavar{p}{\isacharsemicolon}{\kern0pt}\ \isavar{{\isasymGamma}}\ {\isasymturnstile}\ \isaconst{rga{\isachardot}{\kern0pt}zsx{\isacharunderscore}{\kern0pt}jx}\ \isavar{c}\ \isactrlbold {\isacharequal}{\kern0pt}\ \isactrlbold n\isavar{q}{\isasymrbrakk}\ {\isasymLongrightarrow}\ \isaconst{zsx{\isacharunderscore}{\kern0pt}bic}\ \isavar{{\isasymGamma}}\ {\isacharparenleft}{\kern0pt}\isaconst{kst{\isachardot}{\kern0pt}zsx{\isacharunderscore}{\kern0pt}Sat}\ {\isacharparenleft}{\kern0pt}\isactrlbold n{\isasymlbrace}\isavar{{\isasymphi}}{\isasymrbrace}{\isacharparenright}{\kern0pt}\ \isavar{e}{\isacharparenright}{\kern0pt}\ {\isacharparenleft}{\kern0pt}\isavar{F}\ {\isacharparenleft}{\kern0pt}\isavar{ts}\ {\isacharbang}{\kern0pt}\ \isavar{p}{\isacharparenright}{\kern0pt}\ {\isacharparenleft}{\kern0pt}\isavar{ts}\ {\isacharbang}{\kern0pt}\ \isavar{q}{\isacharparenright}{\kern0pt}{\isacharparenright}{\kern0pt}}%
}%
\SNIP{Hybrids-Paper-Statements:thm:zsx-tarski-closed-0}{%
\isakeywordONE{thm}\isamarkupfalse%
\ zsx{\isacharunderscore}{\kern0pt}tarski{\isacharunderscore}{\kern0pt}closed%
\isanewline%
}%
\SNIP{Hybrids-Paper-Statements:thm:zsx-tarski-closed-1}{%
\isa{{\isasymlbrakk}\isaconst{zf{\isacharunderscore}{\kern0pt}syntax{\isachardot}{\kern0pt}zz{\isacharunderscore}{\kern0pt}zwf}\ {\isasymlbrace}\isaconst{roNot}{\isasymrbrace}\ {\isasymlbrace}\isaconst{roOr}{\isasymrbrace}\ {\isasymlbrace}\isaconst{roEq}{\isasymrbrace}\ {\isadigit{1}}{\isadigit{0}}\ {\isadigit{1}}{\isadigit{1}}\ \isavar{{\isasymphi}}{\isacharsemicolon}{\kern0pt}\ \isaconst{Syntax{\isacharunderscore}{\kern0pt}Term{\isachardot}{\kern0pt}closed}\ \isavar{{\isasymphi}}{\isacharsemicolon}{\kern0pt}\ \isaconst{wfcW}\ \isafree{W}\ \isavar{{\isasymGamma}}{\isacharsemicolon}{\kern0pt}\ \isavar{{\isasymGamma}}\ {\isasymturnstile}\ \isafree{sS}\ \isavar{e}{\isasymrbrakk}\ {\isasymLongrightarrow}\ \isaconst{zsx{\isacharunderscore}{\kern0pt}bic}\ \isavar{{\isasymGamma}}\ {\isacharparenleft}{\kern0pt}\isaconst{kst{\isachardot}{\kern0pt}zsx{\isacharunderscore}{\kern0pt}Sat}\ {\isacharparenleft}{\kern0pt}\isactrlbold n{\isasymlbrace}\isavar{{\isasymphi}}{\isasymrbrace}{\isacharparenright}{\kern0pt}\ \isavar{e}{\isacharparenright}{\kern0pt}\ {\isacharparenleft}{\kern0pt}\isaconst{gz{\isacharunderscore}{\kern0pt}tr}\ \isavar{{\isasymphi}}{\isacharparenright}{\kern0pt}}%
}%
\SNIP{Hybrids-Paper-Statements:thm:zsx-tr4-bic-0}{%
\isakeywordONE{thm}\isamarkupfalse%
\ zsx{\isacharunderscore}{\kern0pt}tr{\isadigit{4}}{\isacharunderscore}{\kern0pt}bic%
\isanewline%
}%
\SNIP{Hybrids-Paper-Statements:thm:zsx-tr4-bic-1}{%
\isa{{\isasymlbrakk}{\isasymAnd}\isabound{k}\ \isabound{t}\ \isabound{a}\ \isabound{b}{\isachardot}{\kern0pt}\ {\isacharbrackleft}{\kern0pt}\isabound{k}{\isasymZpinj}\isabound{t}{\isacharbrackright}{\kern0pt}\isavar{F}\ \isabound{a}\ \isabound{b}\ {\isacharequal}{\kern0pt}\ \isavar{F}\ {\isacharparenleft}{\kern0pt}{\isacharbrackleft}{\kern0pt}\isabound{k}{\isasymZpinj}\isabound{t}{\isacharbrackright}{\kern0pt}\isabound{a}{\isacharparenright}{\kern0pt}\ {\isacharparenleft}{\kern0pt}{\isacharbrackleft}{\kern0pt}\isabound{k}{\isasymZpinj}\isabound{t}{\isacharbrackright}{\kern0pt}\isabound{b}{\isacharparenright}{\kern0pt}{\isacharsemicolon}{\kern0pt}\ {\isasymAnd}\isabound{a}\ \isabound{b}{\isachardot}{\kern0pt}\ \isafree{W}\ {\isacharparenleft}{\kern0pt}\isavar{F}\ \isabound{a}\ \isabound{b}{\isacharparenright}{\kern0pt}\ {\isacharequal}{\kern0pt}\ {\isacharparenleft}{\kern0pt}\isafree{W}\ \isabound{a}\ {\isasymand}\ \isafree{W}\ \isabound{b}{\isacharparenright}{\kern0pt}{\isacharsemicolon}{\kern0pt}\ \isavar{{\isasymGamma}}\ {\isasymturnstile}\ \isavar{ia}\ \isactrlbold {\isacharequal}{\kern0pt}\ \isavar{i{\isacharprime}{\kern0pt}}{\isacharsemicolon}{\kern0pt}\ \isavar{{\isasymGamma}}\ {\isasymturnstile}\ \isavar{ja}\ \isactrlbold {\isacharequal}{\kern0pt}\ \isavar{j{\isacharprime}{\kern0pt}}{\isacharsemicolon}{\kern0pt}\ \isavar{{\isasymGamma}}\ {\isasymturnstile}\ \isafree{sEq}\ {\isacharparenleft}{\kern0pt}\isaconst{kfe{\isachardot}{\kern0pt}prj}\ \isavar{i{\isacharprime}{\kern0pt}}\ \isavar{e}{\isacharparenright}{\kern0pt}\ \isavar{x}{\isacharsemicolon}{\kern0pt}\ \isavar{{\isasymGamma}}\ {\isasymturnstile}\ \isafree{sEq}\ {\isacharparenleft}{\kern0pt}\isaconst{kfe{\isachardot}{\kern0pt}prj}\ \isavar{j{\isacharprime}{\kern0pt}}\ \isavar{e}{\isacharparenright}{\kern0pt}\ \isavar{y}{\isacharsemicolon}{\kern0pt}\ \isafree{W}\ \isavar{e}{\isasymrbrakk}\ {\isasymLongrightarrow}\ \isaconst{zsx{\isacharunderscore}{\kern0pt}bic}\ \isavar{{\isasymGamma}}\ {\isacharparenleft}{\kern0pt}\isavar{F}\ {\isacharparenleft}{\kern0pt}\isaconst{kfe{\isachardot}{\kern0pt}prj}\ \isavar{ia}\ \isavar{e}{\isacharparenright}{\kern0pt}\ {\isacharparenleft}{\kern0pt}\isaconst{kfe{\isachardot}{\kern0pt}prj}\ \isavar{ja}\ \isavar{e}{\isacharparenright}{\kern0pt}{\isacharparenright}{\kern0pt}\ {\isacharparenleft}{\kern0pt}\isavar{F}\ \isavar{x}\ \isavar{y}{\isacharparenright}{\kern0pt}}%
}%
\SNIP{Hybrids-Paper-Statements:context:prf-derives-primrec-0}{%
\isakeywordONE{context}\isamarkupfalse%
\ prf{\isacharunderscore}{\kern0pt}derives{\isacharunderscore}{\kern0pt}primrec%
}%
\SNIP{Hybrids-Paper-Statements:thm:n2pr-provesI-0}{%
\isakeywordONE{thm}\isamarkupfalse%
\ n{\isadigit{2}}pr{\isacharunderscore}{\kern0pt}provesI%
\isanewline%
}%
\SNIP{Hybrids-Paper-Statements:thm:n2pr-provesI-1}{%
\isa{{\isasymlbrakk}\isaconst{n{\isadigit{2}}pr}\ {\isacharparenleft}{\kern0pt}{\isasymlambda}\isabound{x}\ \isabound{y}{\isachardot}{\kern0pt}\ {\isasymlbrace}\isavar{P}\ \isabound{x}\ \isabound{y}{\isasymrbrace}{\isacharparenright}{\kern0pt}{\isacharsemicolon}{\kern0pt}\ \isaconst{n{\isadigit{2}}pr}\ {\isacharparenleft}{\kern0pt}{\isasymlambda}\isabound{x}\ \isabound{y}{\isachardot}{\kern0pt}\ {\isasymlbrace}\isavar{H}\ \isabound{x}\ \isabound{y}{\isasymrbrace}{\isacharparenright}{\kern0pt}{\isacharsemicolon}{\kern0pt}\ \isaconst{n{\isadigit{2}}pr}\ {\isacharparenleft}{\kern0pt}{\isasymlambda}\isabound{x}\ \isabound{y}{\isachardot}{\kern0pt}\ {\isasymlbrace}\isavar{c}\ \isabound{x}\ \isabound{y}{\isasymrbrace}{\isacharparenright}{\kern0pt}{\isasymrbrakk}\ {\isasymLongrightarrow}\ \isaconst{n{\isadigit{2}}pr}\ {\isacharparenleft}{\kern0pt}{\isasymlambda}\isabound{x}\ \isabound{y}{\isachardot}{\kern0pt}\ {\isasymlbrace}\isavar{P}\ \isabound{x}\ \isabound{y}\ {\isasymP}{\isasymlbrakk}\isavar{H}\ \isabound{x}\ \isabound{y}\ {\isasymturnstile}\ \isavar{c}\ \isabound{x}\ \isabound{y}{\isasymrbrakk}{\isasymrbrace}{\isacharparenright}{\kern0pt}}%
}%
\SNIP{Hybrids-Paper-Statements:context:zf-syntax-0}{%
\isakeywordONE{context}\isamarkupfalse%
\ zf{\isacharunderscore}{\kern0pt}syntax%
}%
\SNIP{Hybrids-Paper-Statements:thm:pr-ax-0}{%
\isakeywordONE{thm}\isamarkupfalse%
\ pr{\isacharunderscore}{\kern0pt}ax%
\isanewline%
}%
\SNIP{Hybrids-Paper-Statements:thm:pr-ax-1}{%
\isa{\isaconst{zf{\isacharunderscore}{\kern0pt}axiom}\ \isafree{withAC}\ \isavar{c}\ {\isasymLongrightarrow}\ \isavar{P}\ {\isasymD}{\isasymlbrakk}\isavar{{\isasymGamma}}\ {\isasymturnstile}\ \isavar{c}{\isasymrbrakk}}%
}%
\SNIP{Hybrids-Paper-Statements:thm:zz-xwf-prf-empty-0}{%
\isakeywordONE{thm}\isamarkupfalse%
\ zz{\isacharunderscore}{\kern0pt}xwf{\isacharunderscore}{\kern0pt}prf{\isacharunderscore}{\kern0pt}empty%
\isanewline%
}%
\SNIP{Hybrids-Paper-Statements:thm:zz-xwf-prf-empty-1}{%
\isa{\isaconst{zz{\isacharunderscore}{\kern0pt}xwf{\isacharunderscore}{\kern0pt}prf}\ {\isacharbraceleft}{\kern0pt}{\isacharbraceright}{\kern0pt}\ \isavar{ar}\ {\isacharequal}{\kern0pt}\ \isaconst{zz{\isacharunderscore}{\kern0pt}zwf{\isacharunderscore}{\kern0pt}prf}}%
}%
\SNIP{Hybrids-Paper-Statements:context:prf-cl-struct-0}{%
\isakeywordONE{context}\isamarkupfalse%
\ prf{\isacharunderscore}{\kern0pt}cl{\isacharunderscore}{\kern0pt}struct%
}%
\SNIP{Hybrids-Paper-Statements:thm:pr-hyp-0}{%
\isakeywordONE{thm}\isamarkupfalse%
\ pr{\isacharunderscore}{\kern0pt}hyp%
\isanewline%
}%
\SNIP{Hybrids-Paper-Statements:thm:pr-hyp-1}{%
\isa{\isafree{wff}\ \isavar{a}\ {\isasymLongrightarrow}\ \isavar{P}\ {\isasymD}{\isasymlbrakk}\isavar{a}\ {\isasymtriangleright}\ \isavar{{\isasymGamma}}\ {\isasymturnstile}\ \isavar{a}{\isasymrbrakk}}%
}%
\SNIP{Hybrids-Paper-Statements:context:prf-derives-subm-0}{%
\isakeywordONE{context}\isamarkupfalse%
\ prf{\isacharunderscore}{\kern0pt}derives{\isacharunderscore}{\kern0pt}subm%
}%
\SNIP{Hybrids-Paper-Statements:thm:pr-subs-0}{%
\isakeywordONE{thm}\isamarkupfalse%
\ pr{\isacharunderscore}{\kern0pt}subs%
\isanewline%
}%
\SNIP{Hybrids-Paper-Statements:thm:pr-subs-1}{%
\isa{\isavar{P}\ {\isasymC}{\isasymlbrakk}\isavar{H}\ {\isasymturnstile}\ \isavar{c}{\isasymrbrakk}\ {\isasymLongrightarrow}\ \isavar{P}\ {\isasymD}{\isasymlbrakk}\isavar{M}\ {\isasymdownharpoonright}\ \isavar{H}\ {\isasymturnstile}\ \isavar{M}\ {\isasymdownharpoonright}\ \isavar{c}{\isasymrbrakk}}%
}%
\SNIP{Hybrids-Paper-Statements:context:prf-derives+1-0}{%
\isakeywordONE{context}\isamarkupfalse%
\ prf{\isacharunderscore}{\kern0pt}derives%
}%
\SNIP{Hybrids-Paper-Statements:thm:entails-provesE-0}{%
\isakeywordONE{thm}\isamarkupfalse%
\ entails{\isacharunderscore}{\kern0pt}provesE%
\isanewline%
}%
\SNIP{Hybrids-Paper-Statements:thm:entails-provesE-1}{%
\isa{{\isasymlbrakk}\isavar{{\isasymGamma}}\ {\isasymturnstile}\ \isavar{c}{\isacharsemicolon}{\kern0pt}\ {\isasymAnd}\isabound{P}{\isachardot}{\kern0pt}\ \isabound{P}\ {\isasymP}{\isasymlbrakk}\isavar{{\isasymGamma}}\ {\isasymturnstile}\ \isavar{c}{\isasymrbrakk}\ {\isasymLongrightarrow}\ \isavar{p}{\isasymrbrakk}\ {\isasymLongrightarrow}\ \isavar{p}}%
}%
\SNIP{Hybrids-Paper-Statements:context:prf-derives-mono-0}{%
\isakeywordONE{context}\isamarkupfalse%
\ prf{\isacharunderscore}{\kern0pt}derives{\isacharunderscore}{\kern0pt}mono%
}%
\SNIP{Hybrids-Paper-Statements:thm:gzre-entails-byI-0}{%
\isakeywordONE{thm}\isamarkupfalse%
\ gzre{\isacharunderscore}{\kern0pt}entails{\isacharunderscore}{\kern0pt}byI%
\isanewline%
}%
\SNIP{Hybrids-Paper-Statements:thm:gzre-entails-byI-1}{%
\isa{{\isasymlbrakk}{\isasymAnd}\isabound{j}{\isachardot}{\kern0pt}\ \isabound{j}\ {\isasymin}\ \isaconst{set}\ \isavar{Js}\ {\isasymLongrightarrow}\ \isaconst{fst}\ \isabound{j}\ {\isasymturnstile}\ \isaconst{snd}\ \isabound{j}{\isacharsemicolon}{\kern0pt}\ {\isasymAnd}\isabound{P}{\isachardot}{\kern0pt}\ \isaconst{set}\ \isavar{Js}\ {\isasymsubseteq}\ \isaconst{set}\ \isabound{P}\ {\isasymLongrightarrow}\ \isabound{P}\ {\isasymD}{\isasymlbrakk}\isavar{{\isasymGamma}}\ {\isasymturnstile}\ \isavar{c}{\isasymrbrakk}{\isasymrbrakk}\ {\isasymLongrightarrow}\ \isavar{{\isasymGamma}}\ {\isasymturnstile}\ \isavar{c}}%
}%
\SNIP{Hybrids-Paper-Statements:thm:valid-appendI-0}{%
\isakeywordONE{thm}\isamarkupfalse%
\ valid{\isacharunderscore}{\kern0pt}appendI%
\isanewline%
}%
\SNIP{Hybrids-Paper-Statements:thm:valid-appendI-1}{%
\isa{{\isasymlbrakk}\isaconst{valid}\ \isavar{P{\isadigit{1}}{\isachardot}{\kern0pt}{\isadigit{0}}}{\isacharsemicolon}{\kern0pt}\ \isaconst{valid}\ \isavar{P{\isadigit{2}}{\isachardot}{\kern0pt}{\isadigit{0}}}{\isasymrbrakk}\ {\isasymLongrightarrow}\ \isaconst{valid}\ {\isacharparenleft}{\kern0pt}\isavar{P{\isadigit{1}}{\isachardot}{\kern0pt}{\isadigit{0}}}\ {\isacharat}{\kern0pt}\ \isavar{P{\isadigit{2}}{\isachardot}{\kern0pt}{\isadigit{0}}}{\isacharparenright}{\kern0pt}}%
}%
\SNIP{Hybrids-Paper-Statements:context:rim-kit+1-0}{%
\isakeywordONE{context}\isamarkupfalse%
\ rim{\isacharunderscore}{\kern0pt}kit%
}%
\SNIP{Hybrids-Paper-Statements:thm:rim-allqI-0}{%
\isakeywordONE{thm}\isamarkupfalse%
\ rim{\isacharunderscore}{\kern0pt}allqI%
\isanewline%
}%
\SNIP{Hybrids-Paper-Statements:thm:rim-allqI-1}{%
\isa{\isactrlbold v\isactrlsub {\isadigit{0}}\ \isactrlbold N\ {\isasymtriangleright}\ {\isasymupharpoonleft}\isavar{{\isasymGamma}}\ {\isasymturnstile}\ \isavar{b}\ {\isasymLongrightarrow}\ \isavar{{\isasymGamma}}\ {\isasymturnstile}\ \isaconst{allq}\ \isavar{b}}%
}%
\SNIP{Hybrids-Paper-Statements:thm:rim-cm-jn-rec0-0}{%
\isakeywordONE{thm}\isamarkupfalse%
\ rim{\isacharunderscore}{\kern0pt}cm{\isacharunderscore}{\kern0pt}jn{\isacharunderscore}{\kern0pt}rec{\isadigit{0}}%
\isanewline%
}%
\SNIP{Hybrids-Paper-Statements:thm:rim-cm-jn-rec0-1}{%
\isa{{\isasymlbrakk}\isavar{{\isasymGamma}}\ {\isasymturnstile}\ \isavar{y}\ \isactrlbold N{\isacharsemicolon}{\kern0pt}\ \isavar{{\isasymGamma}}\ {\isasymturnstile}\ \isavar{s}\ \isactrlbold N{\isasymrbrakk}\ {\isasymLongrightarrow}\ \isavar{{\isasymGamma}}\ {\isasymturnstile}\ \isaconst{rga{\isachardot}{\kern0pt}dfJn}\ {\isacharparenleft}{\kern0pt}\isaconst{rga{\isachardot}{\kern0pt}gmkRc}\ {\isacharparenleft}{\kern0pt}\isaconst{rga{\isachardot}{\kern0pt}cmNum}\ \isactrlbold {\isadigit{0}}{\isacharparenright}{\kern0pt}\ \isavar{y}\ \isavar{s}{\isacharparenright}{\kern0pt}\ \isavar{y}}%
}%
\SNIP{Hybrids-Paper-Statements:thm:rim-cm-jn-recS-0}{%
\isakeywordONE{thm}\isamarkupfalse%
\ rim{\isacharunderscore}{\kern0pt}cm{\isacharunderscore}{\kern0pt}jn{\isacharunderscore}{\kern0pt}recS%
\isanewline%
}%
\SNIP{Hybrids-Paper-Statements:thm:rim-cm-jn-recS-1}{%
\isa{{\isasymlbrakk}\isavar{{\isasymGamma}}\ {\isasymturnstile}\ \isavar{n}\ \isactrlbold N{\isacharsemicolon}{\kern0pt}\ \isavar{{\isasymGamma}}\ {\isasymturnstile}\ \isavar{y}\ \isactrlbold N{\isacharsemicolon}{\kern0pt}\ \isavar{{\isasymGamma}}\ {\isasymturnstile}\ \isavar{s}\ \isactrlbold N{\isasymrbrakk}\ {\isasymLongrightarrow}\ \isavar{{\isasymGamma}}\ {\isasymturnstile}\ \isaconst{rga{\isachardot}{\kern0pt}dfJn}\ {\isacharparenleft}{\kern0pt}\isaconst{rga{\isachardot}{\kern0pt}gmkRc}\ {\isacharparenleft}{\kern0pt}\isaconst{rga{\isachardot}{\kern0pt}cmNum}\ {\isacharparenleft}{\kern0pt}\isactrlbold S\ \isavar{n}{\isacharparenright}{\kern0pt}{\isacharparenright}{\kern0pt}\ \isavar{y}\ \isavar{s}{\isacharparenright}{\kern0pt}\ {\isacharparenleft}{\kern0pt}\isaconst{rga{\isachardot}{\kern0pt}cmApp}\ {\isacharparenleft}{\kern0pt}\isaconst{rga{\isachardot}{\kern0pt}cmApp}\ \isavar{s}\ {\isacharparenleft}{\kern0pt}\isaconst{rga{\isachardot}{\kern0pt}cmNum}\ \isavar{n}{\isacharparenright}{\kern0pt}{\isacharparenright}{\kern0pt}\ {\isacharparenleft}{\kern0pt}\isaconst{rga{\isachardot}{\kern0pt}gmkRc}\ {\isacharparenleft}{\kern0pt}\isaconst{rga{\isachardot}{\kern0pt}cmNum}\ \isavar{n}{\isacharparenright}{\kern0pt}\ \isavar{y}\ \isavar{s}{\isacharparenright}{\kern0pt}{\isacharparenright}{\kern0pt}}%
}%
\SNIP{Hybrids-Paper-Statements:thm:rim-cm-jn-recv-0}{%
\isakeywordONE{thm}\isamarkupfalse%
\ rim{\isacharunderscore}{\kern0pt}cm{\isacharunderscore}{\kern0pt}jn{\isacharunderscore}{\kern0pt}recv%
\isanewline%
}%
\SNIP{Hybrids-Paper-Statements:thm:rim-cm-jn-recv-1}{%
\isa{{\isasymlbrakk}\isavar{{\isasymGamma}}\ {\isasymturnstile}\ \isaconst{rga{\isachardot}{\kern0pt}cmVal}\ \isavar{x}\ \isavar{n}{\isacharsemicolon}{\kern0pt}\ \isavar{{\isasymGamma}}\ {\isasymturnstile}\ \isavar{x}\ \isactrlbold N{\isacharsemicolon}{\kern0pt}\ \isavar{{\isasymGamma}}\ {\isasymturnstile}\ \isavar{n}\ \isactrlbold N{\isacharsemicolon}{\kern0pt}\ \isavar{{\isasymGamma}}\ {\isasymturnstile}\ \isavar{y}\ \isactrlbold N{\isacharsemicolon}{\kern0pt}\ \isavar{{\isasymGamma}}\ {\isasymturnstile}\ \isavar{s}\ \isactrlbold N{\isasymrbrakk}\ {\isasymLongrightarrow}\ \isavar{{\isasymGamma}}\ {\isasymturnstile}\ \isaconst{rga{\isachardot}{\kern0pt}dfJn}\ {\isacharparenleft}{\kern0pt}\isaconst{rga{\isachardot}{\kern0pt}gmkRc}\ \isavar{x}\ \isavar{y}\ \isavar{s}{\isacharparenright}{\kern0pt}\ {\isacharparenleft}{\kern0pt}\isaconst{rga{\isachardot}{\kern0pt}gmkRc}\ {\isacharparenleft}{\kern0pt}\isaconst{rga{\isachardot}{\kern0pt}cmNum}\ \isavar{n}{\isacharparenright}{\kern0pt}\ \isavar{y}\ \isavar{s}{\isacharparenright}{\kern0pt}}%
}%
\SNIP{Hybrids-Paper-Statements:thm:rim-cm-val-num-0}{%
\isakeywordONE{thm}\isamarkupfalse%
\ rim{\isacharunderscore}{\kern0pt}cm{\isacharunderscore}{\kern0pt}val{\isacharunderscore}{\kern0pt}num%
\isanewline%
}%
\SNIP{Hybrids-Paper-Statements:thm:rim-cm-val-num-1}{%
\isa{\isavar{{\isasymGamma}}\ {\isasymturnstile}\ \isavar{n}\ \isactrlbold N\ {\isasymLongrightarrow}\ \isavar{{\isasymGamma}}\ {\isasymturnstile}\ \isaconst{rga{\isachardot}{\kern0pt}cmVal}\ {\isacharparenleft}{\kern0pt}\isaconst{rga{\isachardot}{\kern0pt}cmNum}\ \isavar{n}{\isacharparenright}{\kern0pt}\ \isavar{n}}%
}%
\SNIP{Hybrids-Paper-Statements:thm:rim-cm-val-suc-0}{%
\isakeywordONE{thm}\isamarkupfalse%
\ rim{\isacharunderscore}{\kern0pt}cm{\isacharunderscore}{\kern0pt}val{\isacharunderscore}{\kern0pt}suc%
\isanewline%
}%
\SNIP{Hybrids-Paper-Statements:thm:rim-cm-val-suc-1}{%
\isa{{\isasymlbrakk}\isavar{{\isasymGamma}}\ {\isasymturnstile}\ \isavar{a}\ \isactrlbold N{\isacharsemicolon}{\kern0pt}\ \isavar{{\isasymGamma}}\ {\isasymturnstile}\ \isavar{n}\ \isactrlbold N{\isacharsemicolon}{\kern0pt}\ \isavar{{\isasymGamma}}\ {\isasymturnstile}\ \isaconst{rga{\isachardot}{\kern0pt}cmVal}\ \isavar{a}\ \isavar{n}{\isasymrbrakk}\ {\isasymLongrightarrow}\ \isavar{{\isasymGamma}}\ {\isasymturnstile}\ \isaconst{rga{\isachardot}{\kern0pt}cmVal}\ {\isacharparenleft}{\kern0pt}\isaconst{rga{\isachardot}{\kern0pt}cmApp}\ \isaconst{rga{\isachardot}{\kern0pt}cmSuc}\ \isavar{a}{\isacharparenright}{\kern0pt}\ {\isacharparenleft}{\kern0pt}\isactrlbold S\ \isavar{n}{\isacharparenright}{\kern0pt}}%
}%
\SNIP{Hybrids-Paper-Statements:thm:rim-cut-list-0}{%
\isakeywordONE{thm}\isamarkupfalse%
\ rim{\isacharunderscore}{\kern0pt}cut{\isacharunderscore}{\kern0pt}list%
\isanewline%
}%
\SNIP{Hybrids-Paper-Statements:thm:rim-cut-list-1}{%
\isa{{\isasymlbrakk}\isaconst{fset{\isacharunderscore}{\kern0pt}of{\isacharunderscore}{\kern0pt}list}\ \isavar{as}\ {\isacharbar}{\kern0pt}{\isasymunion}{\isacharbar}{\kern0pt}\ \isavar{{\isasymGamma}}\ {\isasymturnstile}\ \isavar{c}{\isacharsemicolon}{\kern0pt}\ {\isasymAnd}\isabound{a}{\isachardot}{\kern0pt}\ \isabound{a}\ {\isasymin}\ \isaconst{set}\ \isavar{as}\ {\isasymLongrightarrow}\ \isavar{{\isasymGamma}}\ {\isasymturnstile}\ \isabound{a}{\isasymrbrakk}\ {\isasymLongrightarrow}\ \isavar{{\isasymGamma}}\ {\isasymturnstile}\ \isavar{c}}%
}%
\SNIP{Hybrids-Paper-Statements:thm:rim-df-jn-P0-0}{%
\isakeywordONE{thm}\isamarkupfalse%
\ rim{\isacharunderscore}{\kern0pt}df{\isacharunderscore}{\kern0pt}jn{\isacharunderscore}{\kern0pt}P{\isadigit{0}}%
\isanewline%
}%
\SNIP{Hybrids-Paper-Statements:thm:rim-df-jn-P0-1}{%
\isa{{\isasymlbrakk}\isavar{{\isasymGamma}}\ {\isasymturnstile}\ \isaconst{rga{\isachardot}{\kern0pt}dfJn}\ \isavar{x}\ \isavar{x{\isacharprime}{\kern0pt}}{\isacharsemicolon}{\kern0pt}\ \isavar{{\isasymGamma}}\ {\isasymturnstile}\ \isavar{x}\ \isactrlbold N{\isacharsemicolon}{\kern0pt}\ \isavar{{\isasymGamma}}\ {\isasymturnstile}\ \isavar{x{\isacharprime}{\kern0pt}}\ \isactrlbold N{\isasymrbrakk}\ {\isasymLongrightarrow}\ \isavar{{\isasymGamma}}\ {\isasymturnstile}\ \isaconst{rga{\isachardot}{\kern0pt}dfJn}\ {\isacharparenleft}{\kern0pt}\isaconst{rga{\isachardot}{\kern0pt}dfP{\isadigit{0}}}\ \isavar{x}{\isacharparenright}{\kern0pt}\ {\isacharparenleft}{\kern0pt}\isaconst{rga{\isachardot}{\kern0pt}dfP{\isadigit{0}}}\ \isavar{x{\isacharprime}{\kern0pt}}{\isacharparenright}{\kern0pt}}%
}%
\SNIP{Hybrids-Paper-Statements:thm:rim-df-jn-P1-0}{%
\isakeywordONE{thm}\isamarkupfalse%
\ rim{\isacharunderscore}{\kern0pt}df{\isacharunderscore}{\kern0pt}jn{\isacharunderscore}{\kern0pt}P{\isadigit{1}}%
\isanewline%
}%
\SNIP{Hybrids-Paper-Statements:thm:rim-df-jn-P1-1}{%
\isa{{\isasymlbrakk}\isavar{{\isasymGamma}}\ {\isasymturnstile}\ \isaconst{rga{\isachardot}{\kern0pt}dfJn}\ \isavar{x}\ \isavar{x{\isacharprime}{\kern0pt}}{\isacharsemicolon}{\kern0pt}\ \isavar{{\isasymGamma}}\ {\isasymturnstile}\ \isavar{x}\ \isactrlbold N{\isacharsemicolon}{\kern0pt}\ \isavar{{\isasymGamma}}\ {\isasymturnstile}\ \isavar{x{\isacharprime}{\kern0pt}}\ \isactrlbold N{\isasymrbrakk}\ {\isasymLongrightarrow}\ \isavar{{\isasymGamma}}\ {\isasymturnstile}\ \isaconst{rga{\isachardot}{\kern0pt}dfJn}\ {\isacharparenleft}{\kern0pt}\isaconst{rga{\isachardot}{\kern0pt}dfP{\isadigit{1}}}\ \isavar{x}{\isacharparenright}{\kern0pt}\ {\isacharparenleft}{\kern0pt}\isaconst{rga{\isachardot}{\kern0pt}dfP{\isadigit{1}}}\ \isavar{x{\isacharprime}{\kern0pt}}{\isacharparenright}{\kern0pt}}%
}%
\SNIP{Hybrids-Paper-Statements:thm:rim-df-jn-app-0}{%
\isakeywordONE{thm}\isamarkupfalse%
\ rim{\isacharunderscore}{\kern0pt}df{\isacharunderscore}{\kern0pt}jn{\isacharunderscore}{\kern0pt}app%
\isanewline%
}%
\SNIP{Hybrids-Paper-Statements:thm:rim-df-jn-app-1}{%
\isa{{\isasymlbrakk}\isavar{{\isasymGamma}}\ {\isasymturnstile}\ \isaconst{rga{\isachardot}{\kern0pt}dfJn}\ \isavar{c}\ \isavar{d}{\isacharsemicolon}{\kern0pt}\ \isavar{{\isasymGamma}}\ {\isasymturnstile}\ \isavar{c}\ \isactrlbold N{\isacharsemicolon}{\kern0pt}\ \isavar{{\isasymGamma}}\ {\isasymturnstile}\ \isavar{d}\ \isactrlbold N{\isacharsemicolon}{\kern0pt}\ \isavar{{\isasymGamma}}\ {\isasymturnstile}\ \isavar{a}\ \isactrlbold N{\isasymrbrakk}\ {\isasymLongrightarrow}\ \isavar{{\isasymGamma}}\ {\isasymturnstile}\ \isaconst{rga{\isachardot}{\kern0pt}dfJn}\ {\isacharparenleft}{\kern0pt}\isaconst{rga{\isachardot}{\kern0pt}cmApp}\ \isavar{c}\ \isavar{a}{\isacharparenright}{\kern0pt}\ {\isacharparenleft}{\kern0pt}\isaconst{rga{\isachardot}{\kern0pt}cmApp}\ \isavar{d}\ \isavar{a}{\isacharparenright}{\kern0pt}}%
}%
\SNIP{Hybrids-Paper-Statements:thm:rim-df-jn-refl-0}{%
\isakeywordONE{thm}\isamarkupfalse%
\ rim{\isacharunderscore}{\kern0pt}df{\isacharunderscore}{\kern0pt}jn{\isacharunderscore}{\kern0pt}refl%
\isanewline%
}%
\SNIP{Hybrids-Paper-Statements:thm:rim-df-jn-refl-1}{%
\isa{\isavar{{\isasymGamma}}\ {\isasymturnstile}\ \isavar{y}\ \isactrlbold N\ {\isasymLongrightarrow}\ \isavar{{\isasymGamma}}\ {\isasymturnstile}\ \isaconst{rga{\isachardot}{\kern0pt}dfJn}\ \isavar{y}\ \isavar{y}}%
}%
\SNIP{Hybrids-Paper-Statements:thm:rim-df-jn-trans-0}{%
\isakeywordONE{thm}\isamarkupfalse%
\ rim{\isacharunderscore}{\kern0pt}df{\isacharunderscore}{\kern0pt}jn{\isacharunderscore}{\kern0pt}trans%
\isanewline%
}%
\SNIP{Hybrids-Paper-Statements:thm:rim-df-jn-trans-1}{%
\isa{{\isasymlbrakk}\isavar{{\isasymGamma}}\ {\isasymturnstile}\ \isaconst{rga{\isachardot}{\kern0pt}dfJn}\ \isavar{a}\ \isavar{b}{\isacharsemicolon}{\kern0pt}\ \isavar{{\isasymGamma}}\ {\isasymturnstile}\ \isaconst{rga{\isachardot}{\kern0pt}dfJn}\ \isavar{b}\ \isavar{c}{\isacharsemicolon}{\kern0pt}\ \isavar{{\isasymGamma}}\ {\isasymturnstile}\ \isavar{a}\ \isactrlbold N{\isacharsemicolon}{\kern0pt}\ \isavar{{\isasymGamma}}\ {\isasymturnstile}\ \isavar{b}\ \isactrlbold N{\isacharsemicolon}{\kern0pt}\ \isavar{{\isasymGamma}}\ {\isasymturnstile}\ \isavar{c}\ \isactrlbold N{\isasymrbrakk}\ {\isasymLongrightarrow}\ \isavar{{\isasymGamma}}\ {\isasymturnstile}\ \isaconst{rga{\isachardot}{\kern0pt}dfJn}\ \isavar{a}\ \isavar{c}}%
}%
\SNIP{Hybrids-Paper-Statements:thm:rim-df-jn-val-0}{%
\isakeywordONE{thm}\isamarkupfalse%
\ rim{\isacharunderscore}{\kern0pt}df{\isacharunderscore}{\kern0pt}jn{\isacharunderscore}{\kern0pt}val%
\isanewline%
}%
\SNIP{Hybrids-Paper-Statements:thm:rim-df-jn-val-1}{%
\isa{{\isasymlbrakk}\isavar{{\isasymGamma}}\ {\isasymturnstile}\ \isaconst{rga{\isachardot}{\kern0pt}dfJn}\ \isavar{c}\ \isavar{d}{\isacharsemicolon}{\kern0pt}\ \isavar{{\isasymGamma}}\ {\isasymturnstile}\ \isaconst{rga{\isachardot}{\kern0pt}cmVal}\ \isavar{d}\ \isavar{v}{\isacharsemicolon}{\kern0pt}\ \isavar{{\isasymGamma}}\ {\isasymturnstile}\ \isavar{c}\ \isactrlbold N{\isacharsemicolon}{\kern0pt}\ \isavar{{\isasymGamma}}\ {\isasymturnstile}\ \isavar{d}\ \isactrlbold N{\isacharsemicolon}{\kern0pt}\ \isavar{{\isasymGamma}}\ {\isasymturnstile}\ \isavar{v}\ \isactrlbold N{\isasymrbrakk}\ {\isasymLongrightarrow}\ \isavar{{\isasymGamma}}\ {\isasymturnstile}\ \isaconst{rga{\isachardot}{\kern0pt}cmVal}\ \isavar{c}\ \isavar{v}}%
}%
\SNIP{Hybrids-Paper-Statements:thm:rim-df-perN-I-0}{%
\isakeywordONE{thm}\isamarkupfalse%
\ rim{\isacharunderscore}{\kern0pt}df{\isacharunderscore}{\kern0pt}perN{\isacharunderscore}{\kern0pt}I%
\isanewline%
}%
\SNIP{Hybrids-Paper-Statements:thm:rim-df-perN-I-1}{%
\isa{{\isasymlbrakk}\isavar{{\isasymGamma}}\ {\isasymturnstile}\ \isaconst{rga{\isachardot}{\kern0pt}cmVal}\ \isavar{x}\ \isavar{n}{\isacharsemicolon}{\kern0pt}\ \isavar{{\isasymGamma}}\ {\isasymturnstile}\ \isaconst{rga{\isachardot}{\kern0pt}cmVal}\ \isavar{y}\ \isavar{n}{\isacharsemicolon}{\kern0pt}\ \isavar{{\isasymGamma}}\ {\isasymturnstile}\ \isavar{n}\ \isactrlbold N{\isasymrbrakk}\ {\isasymLongrightarrow}\ \isavar{{\isasymGamma}}\ {\isasymturnstile}\ \isaconst{rga{\isachardot}{\kern0pt}dper}\ \isaconst{DN}\ \isavar{x}\ \isavar{y}}%
}%
\SNIP{Hybrids-Paper-Statements:thm:rim-df-sat-0}{%
\isakeywordONE{thm}\isamarkupfalse%
\ rim{\isacharunderscore}{\kern0pt}df{\isacharunderscore}{\kern0pt}sat%
\isanewline%
}%
\SNIP{Hybrids-Paper-Statements:thm:rim-df-sat-1}{%
\isa{{\isasymlbrakk}\isavar{{\isasymGamma}}\ {\isasymturnstile}\ \isaconst{rga{\isachardot}{\kern0pt}dfJn}\ \isavar{x}\ \isavar{x{\isacharprime}{\kern0pt}}{\isacharsemicolon}{\kern0pt}\ \isavar{{\isasymGamma}}\ {\isasymturnstile}\ \isaconst{rga{\isachardot}{\kern0pt}dfJn}\ \isavar{y}\ \isavar{y{\isacharprime}{\kern0pt}}{\isacharsemicolon}{\kern0pt}\ \isavar{{\isasymGamma}}\ {\isasymturnstile}\ \isaconst{rga{\isachardot}{\kern0pt}dper}\ \isaconst{DN}\ \isavar{x{\isacharprime}{\kern0pt}}\ \isavar{y{\isacharprime}{\kern0pt}}{\isacharsemicolon}{\kern0pt}\ \isavar{{\isasymGamma}}\ {\isasymturnstile}\ \isavar{x}\ \isactrlbold N{\isacharsemicolon}{\kern0pt}\ \isavar{{\isasymGamma}}\ {\isasymturnstile}\ \isavar{y}\ \isactrlbold N{\isacharsemicolon}{\kern0pt}\ \isavar{{\isasymGamma}}\ {\isasymturnstile}\ \isavar{x{\isacharprime}{\kern0pt}}\ \isactrlbold N{\isacharsemicolon}{\kern0pt}\ \isavar{{\isasymGamma}}\ {\isasymturnstile}\ \isavar{y{\isacharprime}{\kern0pt}}\ \isactrlbold N{\isasymrbrakk}\ {\isasymLongrightarrow}\ \isavar{{\isasymGamma}}\ {\isasymturnstile}\ \isaconst{rga{\isachardot}{\kern0pt}dper}\ \isaconst{DN}\ \isavar{x}\ \isavar{y}}%
}%
\SNIP{Hybrids-Paper-Statements:thm:rim-df-sym-0}{%
\isakeywordONE{thm}\isamarkupfalse%
\ rim{\isacharunderscore}{\kern0pt}df{\isacharunderscore}{\kern0pt}sym%
\isanewline%
}%
\SNIP{Hybrids-Paper-Statements:thm:rim-df-sym-1}{%
\isa{{\isasymlbrakk}\isavar{{\isasymGamma}}\ {\isasymturnstile}\ \isaconst{rga{\isachardot}{\kern0pt}dper}\ \isaconst{DN}\ \isavar{x}\ \isavar{y}{\isacharsemicolon}{\kern0pt}\ \isavar{{\isasymGamma}}\ {\isasymturnstile}\ \isavar{x}\ \isactrlbold N{\isacharsemicolon}{\kern0pt}\ \isavar{{\isasymGamma}}\ {\isasymturnstile}\ \isavar{y}\ \isactrlbold N{\isasymrbrakk}\ {\isasymLongrightarrow}\ \isavar{{\isasymGamma}}\ {\isasymturnstile}\ \isaconst{rga{\isachardot}{\kern0pt}dper}\ \isaconst{DN}\ \isavar{y}\ \isavar{x}}%
}%
\SNIP{Hybrids-Paper-Statements:thm:rim-df-trans-0}{%
\isakeywordONE{thm}\isamarkupfalse%
\ rim{\isacharunderscore}{\kern0pt}df{\isacharunderscore}{\kern0pt}trans%
\isanewline%
}%
\SNIP{Hybrids-Paper-Statements:thm:rim-df-trans-1}{%
\isa{{\isasymlbrakk}\isavar{{\isasymGamma}}\ {\isasymturnstile}\ \isaconst{rga{\isachardot}{\kern0pt}dper}\ \isaconst{DN}\ \isavar{x}\ \isavar{y}{\isacharsemicolon}{\kern0pt}\ \isavar{{\isasymGamma}}\ {\isasymturnstile}\ \isaconst{rga{\isachardot}{\kern0pt}dper}\ \isaconst{DN}\ \isavar{y}\ \isavar{z}{\isacharsemicolon}{\kern0pt}\ \isavar{{\isasymGamma}}\ {\isasymturnstile}\ \isavar{x}\ \isactrlbold N{\isacharsemicolon}{\kern0pt}\ \isavar{{\isasymGamma}}\ {\isasymturnstile}\ \isavar{y}\ \isactrlbold N{\isacharsemicolon}{\kern0pt}\ \isavar{{\isasymGamma}}\ {\isasymturnstile}\ \isavar{z}\ \isactrlbold N{\isasymrbrakk}\ {\isasymLongrightarrow}\ \isavar{{\isasymGamma}}\ {\isasymturnstile}\ \isaconst{rga{\isachardot}{\kern0pt}dper}\ \isaconst{DN}\ \isavar{x}\ \isavar{z}}%
}%
\SNIP{Hybrids-Paper-Statements:thm:rim-envN-L-0}{%
\isakeywordONE{thm}\isamarkupfalse%
\ rim{\isacharunderscore}{\kern0pt}envN{\isacharunderscore}{\kern0pt}L%
\isanewline%
}%
\SNIP{Hybrids-Paper-Statements:thm:rim-envN-L-1}{%
\isa{{\isasymlbrakk}{\isasymAnd}\isabound{{\isasymphi}}{\isachardot}{\kern0pt}\ \isavar{{\isasymGamma}}\ {\isasymturnstile}\ \isabound{{\isasymphi}}\ {\isasymLongrightarrow}\ \isavar{{\isasymDelta}}\ {\isasymturnstile}\ \isaconst{lift}\ {\isadigit{0}}\ \isavar{k}\ \isabound{{\isasymphi}}{\isacharsemicolon}{\kern0pt}\ \isaconst{rim{\isacharunderscore}{\kern0pt}envN}\ \isavar{{\isasymGamma}}\ \isavar{{\isasymrho}}{\isasymrbrakk}\ {\isasymLongrightarrow}\ \isaconst{rim{\isacharunderscore}{\kern0pt}envN}\ \isavar{{\isasymDelta}}\ {\isacharparenleft}{\kern0pt}\isaconst{map}\ {\isacharparenleft}{\kern0pt}\isaconst{lift}\ {\isadigit{0}}\ \isavar{k}{\isacharparenright}{\kern0pt}\ \isavar{{\isasymrho}}{\isacharparenright}{\kern0pt}}%
}%
\SNIP{Hybrids-Paper-Statements:thm:rim-exqE-0}{%
\isakeywordONE{thm}\isamarkupfalse%
\ rim{\isacharunderscore}{\kern0pt}exqE%
\isanewline%
}%
\SNIP{Hybrids-Paper-Statements:thm:rim-exqE-1}{%
\isa{{\isasymlbrakk}\isavar{{\isasymGamma}}\ {\isasymturnstile}\ \isaconst{exq}\ \isavar{D}{\isacharsemicolon}{\kern0pt}\ \isavar{D}\ {\isasymtriangleright}\ \isactrlbold v\isactrlsub {\isadigit{0}}\ \isactrlbold N\ {\isasymtriangleright}\ {\isasymupharpoonleft}\isavar{{\isasymGamma}}\ {\isasymturnstile}\ {\isasymupharpoonleft}\isavar{c}{\isasymrbrakk}\ {\isasymLongrightarrow}\ \isavar{{\isasymGamma}}\ {\isasymturnstile}\ \isavar{c}}%
}%
\SNIP{Hybrids-Paper-Statements:thm:rim-gmk-beta-0}{%
\isakeywordONE{thm}\isamarkupfalse%
\ rim{\isacharunderscore}{\kern0pt}gmk{\isacharunderscore}{\kern0pt}beta%
\isanewline%
}%
\SNIP{Hybrids-Paper-Statements:thm:rim-gmk-beta-1}{%
\isa{{\isasymlbrakk}{\isasymforall}\isabound{e}{\isasymin}\isaconst{set}\ \isavar{{\isasymrho}}{\isachardot}{\kern0pt}\ \isavar{{\isasymGamma}}\ {\isasymturnstile}\ \isabound{e}\ \isactrlbold N{\isacharsemicolon}{\kern0pt}\ \isavar{{\isasymGamma}}\ {\isasymturnstile}\ \isavar{a}\ \isactrlbold N{\isasymrbrakk}\ {\isasymLongrightarrow}\ \isavar{{\isasymGamma}}\ {\isasymturnstile}\ \isaconst{rga{\isachardot}{\kern0pt}dfJn}\ {\isacharparenleft}{\kern0pt}\isaconst{rga{\isachardot}{\kern0pt}cmApp}\ {\isacharparenleft}{\kern0pt}\isaconst{rga{\isachardot}{\kern0pt}gmkC}\ {\isacharparenleft}{\kern0pt}\isaconst{gmsLam}\ \isavar{y}{\isacharparenright}{\kern0pt}\ \isavar{{\isasymrho}}{\isacharparenright}{\kern0pt}\ \isavar{a}{\isacharparenright}{\kern0pt}\ {\isacharparenleft}{\kern0pt}\isaconst{rga{\isachardot}{\kern0pt}gmkC}\ \isavar{y}\ {\isacharparenleft}{\kern0pt}\isavar{a}\ {\isacharhash}{\kern0pt}\ \isavar{{\isasymrho}}{\isacharparenright}{\kern0pt}{\isacharparenright}{\kern0pt}}%
}%
\SNIP{Hybrids-Paper-Statements:thm:rim-gmk-beta2-0}{%
\isakeywordONE{thm}\isamarkupfalse%
\ rim{\isacharunderscore}{\kern0pt}gmk{\isacharunderscore}{\kern0pt}beta{\isadigit{2}}%
\isanewline%
}%
\SNIP{Hybrids-Paper-Statements:thm:rim-gmk-beta2-1}{%
\isa{{\isasymlbrakk}{\isasymforall}\isabound{e}{\isasymin}\isaconst{set}\ \isavar{{\isasymrho}}{\isachardot}{\kern0pt}\ \isavar{{\isasymGamma}}\ {\isasymturnstile}\ \isabound{e}\ \isactrlbold N{\isacharsemicolon}{\kern0pt}\ \isavar{{\isasymGamma}}\ {\isasymturnstile}\ \isavar{u}\ \isactrlbold N{\isacharsemicolon}{\kern0pt}\ \isavar{{\isasymGamma}}\ {\isasymturnstile}\ \isavar{v}\ \isactrlbold N{\isasymrbrakk}\ {\isasymLongrightarrow}\ \isavar{{\isasymGamma}}\ {\isasymturnstile}\ \isaconst{rga{\isachardot}{\kern0pt}dfJn}\ {\isacharparenleft}{\kern0pt}\isaconst{rga{\isachardot}{\kern0pt}cmApp}\ {\isacharparenleft}{\kern0pt}\isaconst{rga{\isachardot}{\kern0pt}cmApp}\ {\isacharparenleft}{\kern0pt}\isaconst{rga{\isachardot}{\kern0pt}gmkC}\ {\isacharparenleft}{\kern0pt}\isaconst{gmsLam}\ {\isacharparenleft}{\kern0pt}\isaconst{gmsLam}\ \isavar{z}{\isacharparenright}{\kern0pt}{\isacharparenright}{\kern0pt}\ \isavar{{\isasymrho}}{\isacharparenright}{\kern0pt}\ \isavar{u}{\isacharparenright}{\kern0pt}\ \isavar{v}{\isacharparenright}{\kern0pt}\ {\isacharparenleft}{\kern0pt}\isaconst{rga{\isachardot}{\kern0pt}gmkC}\ \isavar{z}\ {\isacharparenleft}{\kern0pt}\isavar{v}\ {\isacharhash}{\kern0pt}\ \isavar{u}\ {\isacharhash}{\kern0pt}\ \isavar{{\isasymrho}}{\isacharparenright}{\kern0pt}{\isacharparenright}{\kern0pt}}%
}%
\SNIP{Hybrids-Paper-Statements:thm:rim-gmk-jn-case0-0}{%
\isakeywordONE{thm}\isamarkupfalse%
\ rim{\isacharunderscore}{\kern0pt}gmk{\isacharunderscore}{\kern0pt}jn{\isacharunderscore}{\kern0pt}case{\isadigit{0}}%
\isanewline%
}%
\SNIP{Hybrids-Paper-Statements:thm:rim-gmk-jn-case0-1}{%
\isa{{\isasymlbrakk}{\isasymforall}\isabound{e}{\isasymin}\isaconst{set}\ \isavar{{\isasymrho}}{\isachardot}{\kern0pt}\ \isavar{{\isasymGamma}}\ {\isasymturnstile}\ \isabound{e}\ \isactrlbold N{\isacharsemicolon}{\kern0pt}\ \isavar{{\isasymGamma}}\ {\isasymturnstile}\ \isaconst{rga{\isachardot}{\kern0pt}cmVal}\ {\isacharparenleft}{\kern0pt}\isaconst{rga{\isachardot}{\kern0pt}dfP{\isadigit{0}}}\ {\isacharparenleft}{\kern0pt}\isaconst{rga{\isachardot}{\kern0pt}gmkC}\ \isavar{w}\ \isavar{{\isasymrho}}{\isacharparenright}{\kern0pt}{\isacharparenright}{\kern0pt}\ \isactrlbold {\isadigit{0}}{\isasymrbrakk}\ {\isasymLongrightarrow}\ \isavar{{\isasymGamma}}\ {\isasymturnstile}\ \isaconst{rga{\isachardot}{\kern0pt}dfJn}\ {\isacharparenleft}{\kern0pt}\isaconst{rga{\isachardot}{\kern0pt}gmkC}\ {\isacharparenleft}{\kern0pt}\isaconst{gmsD}\ \isavar{w}\ \isavar{y}\ \isavar{z}{\isacharparenright}{\kern0pt}\ \isavar{{\isasymrho}}{\isacharparenright}{\kern0pt}\ {\isacharparenleft}{\kern0pt}\isaconst{rga{\isachardot}{\kern0pt}gmkC}\ \isavar{y}\ {\isacharparenleft}{\kern0pt}\isaconst{rga{\isachardot}{\kern0pt}dfP{\isadigit{1}}}\ {\isacharparenleft}{\kern0pt}\isaconst{rga{\isachardot}{\kern0pt}gmkC}\ \isavar{w}\ \isavar{{\isasymrho}}{\isacharparenright}{\kern0pt}\ {\isacharhash}{\kern0pt}\ \isavar{{\isasymrho}}{\isacharparenright}{\kern0pt}{\isacharparenright}{\kern0pt}}%
}%
\SNIP{Hybrids-Paper-Statements:thm:rim-gmk-jn-case1-0}{%
\isakeywordONE{thm}\isamarkupfalse%
\ rim{\isacharunderscore}{\kern0pt}gmk{\isacharunderscore}{\kern0pt}jn{\isacharunderscore}{\kern0pt}case{\isadigit{1}}%
\isanewline%
}%
\SNIP{Hybrids-Paper-Statements:thm:rim-gmk-jn-case1-1}{%
\isa{{\isasymlbrakk}{\isasymforall}\isabound{e}{\isasymin}\isaconst{set}\ \isavar{{\isasymrho}}{\isachardot}{\kern0pt}\ \isavar{{\isasymGamma}}\ {\isasymturnstile}\ \isabound{e}\ \isactrlbold N{\isacharsemicolon}{\kern0pt}\ \isavar{{\isasymGamma}}\ {\isasymturnstile}\ \isaconst{rga{\isachardot}{\kern0pt}cmVal}\ {\isacharparenleft}{\kern0pt}\isaconst{rga{\isachardot}{\kern0pt}dfP{\isadigit{0}}}\ {\isacharparenleft}{\kern0pt}\isaconst{rga{\isachardot}{\kern0pt}gmkC}\ \isavar{w}\ \isavar{{\isasymrho}}{\isacharparenright}{\kern0pt}{\isacharparenright}{\kern0pt}\ {\isacharparenleft}{\kern0pt}\isactrlbold S\ \isactrlbold {\isadigit{0}}{\isacharparenright}{\kern0pt}{\isasymrbrakk}\ {\isasymLongrightarrow}\ \isavar{{\isasymGamma}}\ {\isasymturnstile}\ \isaconst{rga{\isachardot}{\kern0pt}dfJn}\ {\isacharparenleft}{\kern0pt}\isaconst{rga{\isachardot}{\kern0pt}gmkC}\ {\isacharparenleft}{\kern0pt}\isaconst{gmsD}\ \isavar{w}\ \isavar{y}\ \isavar{z}{\isacharparenright}{\kern0pt}\ \isavar{{\isasymrho}}{\isacharparenright}{\kern0pt}\ {\isacharparenleft}{\kern0pt}\isaconst{rga{\isachardot}{\kern0pt}gmkC}\ \isavar{z}\ {\isacharparenleft}{\kern0pt}\isaconst{rga{\isachardot}{\kern0pt}dfP{\isadigit{1}}}\ {\isacharparenleft}{\kern0pt}\isaconst{rga{\isachardot}{\kern0pt}gmkC}\ \isavar{w}\ \isavar{{\isasymrho}}{\isacharparenright}{\kern0pt}\ {\isacharhash}{\kern0pt}\ \isavar{{\isasymrho}}{\isacharparenright}{\kern0pt}{\isacharparenright}{\kern0pt}}%
}%
\SNIP{Hybrids-Paper-Statements:thm:rim-gmk-jn-finrec-0}{%
\isakeywordONE{thm}\isamarkupfalse%
\ rim{\isacharunderscore}{\kern0pt}gmk{\isacharunderscore}{\kern0pt}jn{\isacharunderscore}{\kern0pt}finrec%
\isanewline%
}%
\SNIP{Hybrids-Paper-Statements:thm:rim-gmk-jn-finrec-1}{%
\isa{{\isasymlbrakk}{\isasymforall}\isabound{e}{\isasymin}\isaconst{set}\ \isavar{cs}{\isachardot}{\kern0pt}\ \isavar{{\isasymGamma}}\ {\isasymturnstile}\ \isabound{e}\ \isactrlbold N{\isacharsemicolon}{\kern0pt}\ \isavar{{\isasymGamma}}\ {\isasymturnstile}\ \isaconst{rga{\isachardot}{\kern0pt}cmVal}\ \isavar{x}\ {\isacharparenleft}{\kern0pt}\isactrlbold n\isavar{m}{\isacharparenright}{\kern0pt}{\isacharsemicolon}{\kern0pt}\ \isavar{{\isasymGamma}}\ {\isasymturnstile}\ \isavar{x}\ \isactrlbold N{\isacharsemicolon}{\kern0pt}\ \isavar{m}\ {\isacharless}{\kern0pt}\ \isaconst{length}\ \isavar{cs}{\isasymrbrakk}\ {\isasymLongrightarrow}\ \isavar{{\isasymGamma}}\ {\isasymturnstile}\ \isaconst{rga{\isachardot}{\kern0pt}dfJn}\ {\isacharparenleft}{\kern0pt}\isaconst{rga{\isachardot}{\kern0pt}cmApp}\ {\isacharparenleft}{\kern0pt}\isaconst{rga{\isachardot}{\kern0pt}gmkRc}\ \isavar{x}\ {\isacharparenleft}{\kern0pt}\isaconst{rga{\isachardot}{\kern0pt}gmk{\isacharunderscore}{\kern0pt}tupC}\ \isavar{cs}{\isacharparenright}{\kern0pt}\ {\isacharparenleft}{\kern0pt}\isaconst{rga{\isachardot}{\kern0pt}cmApp}\ \isaconst{rga{\isachardot}{\kern0pt}cmK}\ \isaconst{rga{\isachardot}{\kern0pt}gmkSh}{\isacharparenright}{\kern0pt}{\isacharparenright}{\kern0pt}\ \isaconst{rga{\isachardot}{\kern0pt}cmK}{\isacharparenright}{\kern0pt}\ {\isacharparenleft}{\kern0pt}\isavar{cs}\ {\isacharbang}{\kern0pt}\ \isavar{m}{\isacharparenright}{\kern0pt}}%
}%
\SNIP{Hybrids-Paper-Statements:thm:rim-gmk-jn-split-0}{%
\isakeywordONE{thm}\isamarkupfalse%
\ rim{\isacharunderscore}{\kern0pt}gmk{\isacharunderscore}{\kern0pt}jn{\isacharunderscore}{\kern0pt}split%
\isanewline%
}%
\SNIP{Hybrids-Paper-Statements:thm:rim-gmk-jn-split-1}{%
\isa{{\isasymforall}\isabound{e}{\isasymin}\isaconst{set}\ \isavar{{\isasymrho}}{\isachardot}{\kern0pt}\ \isavar{{\isasymGamma}}\ {\isasymturnstile}\ \isabound{e}\ \isactrlbold N\ {\isasymLongrightarrow}\ \isavar{{\isasymGamma}}\ {\isasymturnstile}\ \isaconst{rga{\isachardot}{\kern0pt}dfJn}\ {\isacharparenleft}{\kern0pt}\isaconst{rga{\isachardot}{\kern0pt}gmkC}\ {\isacharparenleft}{\kern0pt}\isaconst{gmsE}\ \isavar{w}\ \isavar{z}{\isacharparenright}{\kern0pt}\ \isavar{{\isasymrho}}{\isacharparenright}{\kern0pt}\ {\isacharparenleft}{\kern0pt}\isaconst{rga{\isachardot}{\kern0pt}gmkC}\ \isavar{z}\ {\isacharparenleft}{\kern0pt}\isaconst{rga{\isachardot}{\kern0pt}dfP{\isadigit{1}}}\ {\isacharparenleft}{\kern0pt}\isaconst{rga{\isachardot}{\kern0pt}gmkC}\ \isavar{w}\ \isavar{{\isasymrho}}{\isacharparenright}{\kern0pt}\ {\isacharhash}{\kern0pt}\ \isaconst{rga{\isachardot}{\kern0pt}dfP{\isadigit{0}}}\ {\isacharparenleft}{\kern0pt}\isaconst{rga{\isachardot}{\kern0pt}gmkC}\ \isavar{w}\ \isavar{{\isasymrho}}{\isacharparenright}{\kern0pt}\ {\isacharhash}{\kern0pt}\ \isavar{{\isasymrho}}{\isacharparenright}{\kern0pt}{\isacharparenright}{\kern0pt}}%
}%
\SNIP{Hybrids-Paper-Statements:thm:rim-matP-E-0}{%
\isakeywordONE{thm}\isamarkupfalse%
\ rim{\isacharunderscore}{\kern0pt}matP{\isacharunderscore}{\kern0pt}E%
\isanewline%
}%
\SNIP{Hybrids-Paper-Statements:thm:rim-matP-E-1}{%
\isa{{\isasymlbrakk}\isaconst{gmk{\isacharunderscore}{\kern0pt}pos}\ \isavar{X}{\isacharsemicolon}{\kern0pt}\ \isavar{{\isasymGamma}}\ {\isasymturnstile}\ \isaconst{gmk{\isacharunderscore}{\kern0pt}per}\ \isavar{X}\ \isavar{{\isasymtau}}\ \isavar{{\isasymrho}}\ \isavar{x}\ \isavar{x{\isacharprime}{\kern0pt}}{\isacharsemicolon}{\kern0pt}\ \isaconst{rim{\isacharunderscore}{\kern0pt}envN}\ \isavar{{\isasymGamma}}\ \isavar{{\isasymrho}}{\isacharsemicolon}{\kern0pt}\ \isavar{{\isasymGamma}}\ {\isasymturnstile}\ \isavar{x}\ \isactrlbold N{\isacharsemicolon}{\kern0pt}\ \isavar{{\isasymGamma}}\ {\isasymturnstile}\ \isavar{x{\isacharprime}{\kern0pt}}\ \isactrlbold N{\isasymrbrakk}\ {\isasymLongrightarrow}\ \isavar{{\isasymGamma}}\ {\isasymturnstile}\ \isaconst{exq}\ {\isacharparenleft}{\kern0pt}\isaconst{gmk{\isacharunderscore}{\kern0pt}mat}\ \isavar{X}\ \isavar{{\isasymtau}}\ {\isacharparenleft}{\kern0pt}\isaconst{map}\ \isaconst{lift{\isacharunderscore}{\kern0pt}{\isadigit{0}}{\isacharunderscore}{\kern0pt}{\isadigit{1}}}\ \isavar{{\isasymrho}}{\isacharparenright}{\kern0pt}\ {\isacharparenleft}{\kern0pt}{\isasymupharpoonleft}\isavar{x}{\isacharparenright}{\kern0pt}\ {\isacharparenleft}{\kern0pt}{\isasymupharpoonleft}\isavar{x{\isacharprime}{\kern0pt}}{\isacharparenright}{\kern0pt}\ \isactrlbold v\isactrlsub {\isadigit{0}}{\isacharparenright}{\kern0pt}}%
}%
\SNIP{Hybrids-Paper-Statements:thm:rim-matP-I-0}{%
\isakeywordONE{thm}\isamarkupfalse%
\ rim{\isacharunderscore}{\kern0pt}matP{\isacharunderscore}{\kern0pt}I%
\isanewline%
}%
\SNIP{Hybrids-Paper-Statements:thm:rim-matP-I-1}{%
\isa{{\isasymlbrakk}\isaconst{gmk{\isacharunderscore}{\kern0pt}pos}\ \isavar{X}{\isacharsemicolon}{\kern0pt}\ \isavar{{\isasymGamma}}\ {\isasymturnstile}\ \isaconst{gmk{\isacharunderscore}{\kern0pt}mat}\ \isavar{X}\ \isavar{{\isasymtau}}\ \isavar{{\isasymrho}}\ \isavar{x}\ \isavar{x{\isacharprime}{\kern0pt}}\ \isavar{w}{\isacharsemicolon}{\kern0pt}\ \isaconst{rim{\isacharunderscore}{\kern0pt}envN}\ \isavar{{\isasymGamma}}\ \isavar{{\isasymrho}}{\isacharsemicolon}{\kern0pt}\ \isavar{{\isasymGamma}}\ {\isasymturnstile}\ \isavar{x}\ \isactrlbold N{\isacharsemicolon}{\kern0pt}\ \isavar{{\isasymGamma}}\ {\isasymturnstile}\ \isavar{x{\isacharprime}{\kern0pt}}\ \isactrlbold N{\isacharsemicolon}{\kern0pt}\ \isavar{{\isasymGamma}}\ {\isasymturnstile}\ \isavar{w}\ \isactrlbold N{\isasymrbrakk}\ {\isasymLongrightarrow}\ \isavar{{\isasymGamma}}\ {\isasymturnstile}\ \isaconst{gmk{\isacharunderscore}{\kern0pt}per}\ \isavar{X}\ \isavar{{\isasymtau}}\ \isavar{{\isasymrho}}\ \isavar{x}\ \isavar{x{\isacharprime}{\kern0pt}}}%
}%
\SNIP{Hybrids-Paper-Statements:thm:rim-pack-0}{%
\isakeywordONE{thm}\isamarkupfalse%
\ rim{\isacharunderscore}{\kern0pt}pack%
\isanewline%
}%
\SNIP{Hybrids-Paper-Statements:thm:rim-pack-1}{%
\isa{{\isasymlbrakk}\isavar{{\isasymGamma}}\ {\isasymturnstile}\ \isaconst{exq}\ \isavar{P}{\isacharsemicolon}{\kern0pt}\ \isavar{{\isasymGamma}}\ {\isasymturnstile}\ \isaconst{exq}\ \isavar{Q}{\isacharsemicolon}{\kern0pt}\ \isafree{W}\ \isavar{P}{\isacharsemicolon}{\kern0pt}\ \isafree{W}\ \isavar{Q}{\isacharsemicolon}{\kern0pt}\ {\isasymAnd}\isabound{{\isasymDelta}}{\isachardot}{\kern0pt}\ {\isasymlbrakk}{\isasymAnd}\isabound{{\isasymphi}}{\isachardot}{\kern0pt}\ \isavar{{\isasymGamma}}\ {\isasymturnstile}\ \isabound{{\isasymphi}}\ {\isasymLongrightarrow}\ \isabound{{\isasymDelta}}\ {\isasymturnstile}\ \isaconst{lift}\ {\isadigit{0}}\ {\isadigit{2}}\ \isabound{{\isasymphi}}{\isacharsemicolon}{\kern0pt}\ \isabound{{\isasymDelta}}\ {\isasymturnstile}\ {\isasymupharpoonleft}\isavar{P}{\isacharsemicolon}{\kern0pt}\ \isabound{{\isasymDelta}}\ {\isasymturnstile}\ \isaconst{lift}\ {\isadigit{1}}\ {\isadigit{1}}\ \isavar{Q}{\isacharsemicolon}{\kern0pt}\ \isabound{{\isasymDelta}}\ {\isasymturnstile}\ \isactrlbold v\isactrlsub {\isadigit{0}}\ \isactrlbold N{\isacharsemicolon}{\kern0pt}\ \isabound{{\isasymDelta}}\ {\isasymturnstile}\ \isaconst{trmVar}\ {\isadigit{1}}\ \isactrlbold N{\isasymrbrakk}\ {\isasymLongrightarrow}\ \isabound{{\isasymDelta}}\ {\isasymturnstile}\ \isaconst{bsub}\ {\isacharparenleft}{\kern0pt}\isaconst{rga{\isachardot}{\kern0pt}cpPair}\ {\isacharparenleft}{\kern0pt}\isaconst{trmVar}\ {\isadigit{1}}{\isacharparenright}{\kern0pt}\ \isactrlbold v\isactrlsub {\isadigit{0}}{\isacharparenright}{\kern0pt}\ {\isacharparenleft}{\kern0pt}\isaconst{lift}\ {\isadigit{1}}\ {\isadigit{1}}\ {\isacharparenleft}{\kern0pt}\isaconst{lift}\ {\isadigit{1}}\ {\isadigit{1}}\ \isavar{G}{\isacharparenright}{\kern0pt}{\isacharparenright}{\kern0pt}{\isasymrbrakk}\ {\isasymLongrightarrow}\ \isavar{{\isasymGamma}}\ {\isasymturnstile}\ \isaconst{exq}\ \isavar{G}}%
}%
\SNIP{Hybrids-Paper-Statements:thm:rim-viaE-0}{%
\isakeywordONE{thm}\isamarkupfalse%
\ rim{\isacharunderscore}{\kern0pt}viaE%
\isanewline%
}%
\SNIP{Hybrids-Paper-Statements:thm:rim-viaE-1}{%
\isa{{\isasymlbrakk}{\isasymAnd}\isabound{{\isasymDelta}}{\isachardot}{\kern0pt}\ {\isasymlbrakk}{\isasymforall}\isabound{e}{\isasymin}\isaconst{set}\ {\isacharparenleft}{\kern0pt}\isaconst{map}\ \isaconst{trmVar}\ {\isacharbrackleft}{\kern0pt}{\isadigit{0}}{\isachardot}{\kern0pt}{\isachardot}{\kern0pt}{\isacharless}{\kern0pt}\isaconst{length}\ \isavar{{\isasymrho}}{\isacharbrackright}{\kern0pt}{\isacharparenright}{\kern0pt}{\isachardot}{\kern0pt}\ \isaconst{prf{\isacharunderscore}{\kern0pt}derives{\isachardot}{\kern0pt}entails}\ \isaconst{rga{\isachardot}{\kern0pt}derives}\ \isabound{{\isasymDelta}}\ {\isacharparenleft}{\kern0pt}\isabound{e}\ \isactrlbold N{\isacharparenright}{\kern0pt}{\isacharsemicolon}{\kern0pt}\ \isaconst{list{\isacharunderscore}{\kern0pt}all}\ {\isacharparenleft}{\kern0pt}\isaconst{prf{\isacharunderscore}{\kern0pt}derives{\isachardot}{\kern0pt}entails}\ \isaconst{rga{\isachardot}{\kern0pt}derives}\ \isabound{{\isasymDelta}}{\isacharparenright}{\kern0pt}\ \isavar{as}{\isasymrbrakk}\ {\isasymLongrightarrow}\ \isaconst{prf{\isacharunderscore}{\kern0pt}derives{\isachardot}{\kern0pt}entails}\ \isaconst{rga{\isachardot}{\kern0pt}derives}\ \isabound{{\isasymDelta}}\ \isavar{c}{\isacharsemicolon}{\kern0pt}\ \isaconst{list{\isacharunderscore}{\kern0pt}all}\ \isaconst{wft}\ \isavar{as}{\isacharsemicolon}{\kern0pt}\ \isaconst{list{\isacharunderscore}{\kern0pt}all}\ \isafree{W}\ \isavar{hs}{\isacharsemicolon}{\kern0pt}\ {\isasymforall}\isabound{e}{\isasymin}\isaconst{set}\ \isavar{{\isasymrho}}{\isachardot}{\kern0pt}\ \isavar{{\isasymGamma}}\ {\isasymturnstile}\ \isabound{e}\ \isactrlbold N{\isacharsemicolon}{\kern0pt}\ \isaconst{list{\isacharunderscore}{\kern0pt}all}\ {\isacharparenleft}{\kern0pt}{\isasymlambda}\isabound{a}{\isachardot}{\kern0pt}\ \isavar{{\isasymGamma}}\ {\isasymturnstile}\ \isaconst{rim{\isacharunderscore}{\kern0pt}sb}\ {\isacharparenleft}{\kern0pt}\isavar{{\isasymrho}}\ {\isacharat}{\kern0pt}\ \isavar{hs}{\isacharparenright}{\kern0pt}\ {\isasymdownharpoonleft}\ \isabound{a}{\isacharparenright}{\kern0pt}\ \isavar{as}{\isacharsemicolon}{\kern0pt}\ \isaconst{rim{\isacharunderscore}{\kern0pt}sb}\ {\isacharparenleft}{\kern0pt}\isavar{{\isasymrho}}\ {\isacharat}{\kern0pt}\ \isavar{hs}{\isacharparenright}{\kern0pt}\ {\isasymdownharpoonleft}\ \isavar{c}\ {\isacharequal}{\kern0pt}\ \isavar{c{\isacharprime}{\kern0pt}}{\isasymrbrakk}\ {\isasymLongrightarrow}\ \isavar{{\isasymGamma}}\ {\isasymturnstile}\ \isavar{c{\isacharprime}{\kern0pt}}}%
}%
\SNIP{Hybrids-Paper-Statements:thm:rim-viaS-0}{%
\isakeywordONE{thm}\isamarkupfalse%
\ rim{\isacharunderscore}{\kern0pt}viaS%
\isanewline%
}%
\SNIP{Hybrids-Paper-Statements:thm:rim-viaS-1}{%
\isa{{\isasymlbrakk}{\isasymAnd}\isabound{{\isasymDelta}}{\isachardot}{\kern0pt}\ \isaconst{list{\isacharunderscore}{\kern0pt}all}\ {\isacharparenleft}{\kern0pt}\isaconst{prf{\isacharunderscore}{\kern0pt}derives{\isachardot}{\kern0pt}entails}\ \isaconst{rga{\isachardot}{\kern0pt}derives}\ \isabound{{\isasymDelta}}{\isacharparenright}{\kern0pt}\ \isavar{as}\ {\isasymLongrightarrow}\ \isaconst{prf{\isacharunderscore}{\kern0pt}derives{\isachardot}{\kern0pt}entails}\ \isaconst{rga{\isachardot}{\kern0pt}derives}\ \isabound{{\isasymDelta}}\ \isavar{c}{\isacharsemicolon}{\kern0pt}\ \isaconst{list{\isacharunderscore}{\kern0pt}all}\ \isaconst{wft}\ \isavar{as}{\isacharsemicolon}{\kern0pt}\ \isaconst{list{\isacharunderscore}{\kern0pt}all}\ \isafree{W}\ \isavar{ts}{\isacharsemicolon}{\kern0pt}\ \isaconst{list{\isacharunderscore}{\kern0pt}all}\ {\isacharparenleft}{\kern0pt}{\isasymlambda}\isabound{a}{\isachardot}{\kern0pt}\ \isavar{{\isasymGamma}}\ {\isasymturnstile}\ \isaconst{rim{\isacharunderscore}{\kern0pt}sb}\ \isavar{ts}\ {\isasymdownharpoonleft}\ \isabound{a}{\isacharparenright}{\kern0pt}\ \isavar{as}{\isacharsemicolon}{\kern0pt}\ \isaconst{rim{\isacharunderscore}{\kern0pt}sb}\ \isavar{ts}\ {\isasymdownharpoonleft}\ \isavar{c}\ {\isacharequal}{\kern0pt}\ \isavar{c{\isacharprime}{\kern0pt}}{\isasymrbrakk}\ {\isasymLongrightarrow}\ \isavar{{\isasymGamma}}\ {\isasymturnstile}\ \isavar{c{\isacharprime}{\kern0pt}}}%
}%
\SNIP{Hybrids-Paper-Statements:thm:rim-hyp-per+1-0}{%
\isakeywordONE{thm}\isamarkupfalse%
\ rim{\isacharunderscore}{\kern0pt}hyp{\isacharunderscore}{\kern0pt}per%
\isanewline%
}%
\SNIP{Hybrids-Paper-Statements:thm:rim-hyp-per+1-1}{%
\isa{{\isasymlbrakk}\isavar{{\isasymGamma}}\ {\isasymturnstile}\ \isaconst{rim{\isacharunderscore}{\kern0pt}hyp}\ \isavar{imp}\ \isavar{X}\ \isavar{{\isasymtau}}\ \isavar{{\isasymrho}}\ \isavar{x}\ \isavar{x{\isacharprime}{\kern0pt}}\ \isavar{w}{\isacharsemicolon}{\kern0pt}\ \isaconst{rim{\isacharunderscore}{\kern0pt}envN}\ \isavar{{\isasymGamma}}\ \isavar{{\isasymrho}}{\isacharsemicolon}{\kern0pt}\ \isavar{{\isasymGamma}}\ {\isasymturnstile}\ \isavar{x}\ \isactrlbold N{\isacharsemicolon}{\kern0pt}\ \isavar{{\isasymGamma}}\ {\isasymturnstile}\ \isavar{x{\isacharprime}{\kern0pt}}\ \isactrlbold N{\isacharsemicolon}{\kern0pt}\ \isavar{{\isasymGamma}}\ {\isasymturnstile}\ \isavar{w}\ \isactrlbold N{\isasymrbrakk}\ {\isasymLongrightarrow}\ \isavar{{\isasymGamma}}\ {\isasymturnstile}\ \isaconst{rim{\isacharunderscore}{\kern0pt}per}\ \isavar{imp}\ \isavar{X}\ \isavar{{\isasymtau}}\ \isavar{{\isasymrho}}\ \isavar{x}\ \isavar{x{\isacharprime}{\kern0pt}}}%
}%
\SNIP{Hybrids-Paper-Statements:context:rim-host-top+1-0}{%
\isakeywordONE{context}\isamarkupfalse%
\ rim{\isacharunderscore}{\kern0pt}host{\isacharunderscore}{\kern0pt}top%
}%
\SNIP{Hybrids-Paper-Statements:thm:rim-soundT-0}{%
\isakeywordONE{thm}\isamarkupfalse%
\ rim{\isacharunderscore}{\kern0pt}soundT%
\isanewline%
}%
\SNIP{Hybrids-Paper-Statements:thm:rim-soundT-1}{%
\isa{{\isasymlbrakk}\isaconst{gml{\isacharunderscore}{\kern0pt}der}\ \isavar{J}{\isacharsemicolon}{\kern0pt}\ \isaconst{gms{\isacharunderscore}{\kern0pt}gml{\isacharunderscore}{\kern0pt}vctx}\ {\isacharparenleft}{\kern0pt}\isaconst{gms{\isacharunderscore}{\kern0pt}gml{\isacharunderscore}{\kern0pt}ctx}\ \isavar{J}{\isacharparenright}{\kern0pt}{\isasymrbrakk}\ {\isasymLongrightarrow}\ \isaconst{rimT{\isachardot}{\kern0pt}rim{\isacharunderscore}{\kern0pt}holds}\ \isavar{J}}%
}%
\SNIP{Hybrids-Paper-Statements:context:gms-tgt-0}{%
\isakeywordONE{context}\isamarkupfalse%
\ gms{\isacharunderscore}{\kern0pt}tgt%
}%
\SNIP{Hybrids-Paper-Statements:thm:s-subTy-0}{%
\isakeywordONE{thm}\isamarkupfalse%
\ s{\isacharunderscore}{\kern0pt}subTy%
\isanewline%
}%
\SNIP{Hybrids-Paper-Statements:thm:s-subTy-1}{%
\isa{{\isasymlbrakk}\isafree{sE}\ \isavar{{\isasymDelta}}\ \isavar{x}\ \isavar{X}{\isacharsemicolon}{\kern0pt}\ \isafree{sT}\ {\isacharparenleft}{\kern0pt}\isafree{sExt}\ \isavar{X}\ \isavar{{\isasymDelta}}{\isacharparenright}{\kern0pt}\ \isavar{Y}{\isasymrbrakk}\ {\isasymLongrightarrow}\ \isafree{sT}\ \isavar{{\isasymDelta}}\ {\isacharparenleft}{\kern0pt}\isafree{stT}\ {\isacharparenleft}{\kern0pt}\isaconst{case{\isacharunderscore}{\kern0pt}nat}\ \isavar{x}\ \isafree{sVr}{\isacharparenright}{\kern0pt}\ \isavar{Y}{\isacharparenright}{\kern0pt}}%
}%
\SNIP{Hybrids-Paper-Statements:thm:s-subTyEq-0}{%
\isakeywordONE{thm}\isamarkupfalse%
\ s{\isacharunderscore}{\kern0pt}subTyEq%
\isanewline%
}%
\SNIP{Hybrids-Paper-Statements:thm:s-subTyEq-1}{%
\isa{{\isasymlbrakk}\isafree{sEE}\ \isavar{{\isasymDelta}}\ \isavar{x}\ \isavar{x{\isacharprime}{\kern0pt}}\ \isavar{X}{\isacharsemicolon}{\kern0pt}\ \isafree{sTE}\ {\isacharparenleft}{\kern0pt}\isafree{sExt}\ \isavar{X}\ \isavar{{\isasymDelta}}{\isacharparenright}{\kern0pt}\ \isavar{Y}\ \isavar{Y{\isacharprime}{\kern0pt}}{\isasymrbrakk}\ {\isasymLongrightarrow}\ \isafree{sTE}\ \isavar{{\isasymDelta}}\ {\isacharparenleft}{\kern0pt}\isafree{stT}\ {\isacharparenleft}{\kern0pt}\isaconst{case{\isacharunderscore}{\kern0pt}nat}\ \isavar{x}\ \isafree{sVr}{\isacharparenright}{\kern0pt}\ \isavar{Y}{\isacharparenright}{\kern0pt}\ {\isacharparenleft}{\kern0pt}\isafree{stT}\ {\isacharparenleft}{\kern0pt}\isaconst{case{\isacharunderscore}{\kern0pt}nat}\ \isavar{x{\isacharprime}{\kern0pt}}\ \isafree{sVr}{\isacharparenright}{\kern0pt}\ \isavar{Y{\isacharprime}{\kern0pt}}{\isacharparenright}{\kern0pt}}%
}%
\SNIP{Hybrids-Paper-Statements:thm:s-wkEE-0}{%
\isakeywordONE{thm}\isamarkupfalse%
\ s{\isacharunderscore}{\kern0pt}wkEE%
\isanewline%
}%
\SNIP{Hybrids-Paper-Statements:thm:s-wkEE-1}{%
\isa{{\isasymlbrakk}\isafree{sEE}\ \isavar{{\isasymDelta}}\ \isavar{x}\ \isavar{y}\ \isavar{X}{\isacharsemicolon}{\kern0pt}\ \isafree{sT}\ \isavar{{\isasymDelta}}\ \isavar{Y}{\isasymrbrakk}\ {\isasymLongrightarrow}\ \isafree{sEE}\ {\isacharparenleft}{\kern0pt}\isafree{sExt}\ \isavar{Y}\ \isavar{{\isasymDelta}}{\isacharparenright}{\kern0pt}\ {\isacharparenleft}{\kern0pt}\isafree{stO}\ {\isacharparenleft}{\kern0pt}{\isasymlambda}\isabound{j}{\isachardot}{\kern0pt}\ \isafree{sVr}\ {\isacharparenleft}{\kern0pt}\isaconst{Suc}\ \isabound{j}{\isacharparenright}{\kern0pt}{\isacharparenright}{\kern0pt}\ \isavar{x}{\isacharparenright}{\kern0pt}\ {\isacharparenleft}{\kern0pt}\isafree{stO}\ {\isacharparenleft}{\kern0pt}{\isasymlambda}\isabound{j}{\isachardot}{\kern0pt}\ \isafree{sVr}\ {\isacharparenleft}{\kern0pt}\isaconst{Suc}\ \isabound{j}{\isacharparenright}{\kern0pt}{\isacharparenright}{\kern0pt}\ \isavar{y}{\isacharparenright}{\kern0pt}\ {\isacharparenleft}{\kern0pt}\isafree{stT}\ {\isacharparenleft}{\kern0pt}{\isasymlambda}\isabound{j}{\isachardot}{\kern0pt}\ \isafree{sVr}\ {\isacharparenleft}{\kern0pt}\isaconst{Suc}\ \isabound{j}{\isacharparenright}{\kern0pt}{\isacharparenright}{\kern0pt}\ \isavar{X}{\isacharparenright}{\kern0pt}}%
}%
\SNIP{Hybrids-Paper-Statements:thm:s-wkT-0}{%
\isakeywordONE{thm}\isamarkupfalse%
\ s{\isacharunderscore}{\kern0pt}wkT%
\isanewline%
}%
\SNIP{Hybrids-Paper-Statements:thm:s-wkT-1}{%
\isa{{\isasymlbrakk}\isafree{sT}\ \isavar{{\isasymDelta}}\ \isavar{X}{\isacharsemicolon}{\kern0pt}\ \isafree{sT}\ \isavar{{\isasymDelta}}\ \isavar{Y}{\isasymrbrakk}\ {\isasymLongrightarrow}\ \isafree{sT}\ {\isacharparenleft}{\kern0pt}\isafree{sExt}\ \isavar{Y}\ \isavar{{\isasymDelta}}{\isacharparenright}{\kern0pt}\ {\isacharparenleft}{\kern0pt}\isafree{stT}\ {\isacharparenleft}{\kern0pt}{\isasymlambda}\isabound{j}{\isachardot}{\kern0pt}\ \isafree{sVr}\ {\isacharparenleft}{\kern0pt}\isaconst{Suc}\ \isabound{j}{\isacharparenright}{\kern0pt}{\isacharparenright}{\kern0pt}\ \isavar{X}{\isacharparenright}{\kern0pt}}%
}%
\SNIP{Hybrids-Paper-Statements:context:gms-xid-0}{%
\isakeywordONE{context}\isamarkupfalse%
\ gms{\isacharunderscore}{\kern0pt}xid%
}%
\SNIP{Hybrids-Paper-Statements:thm:s-uip-0}{%
\isakeywordONE{thm}\isamarkupfalse%
\ s{\isacharunderscore}{\kern0pt}uip%
\isanewline%
}%
\SNIP{Hybrids-Paper-Statements:thm:s-uip-1}{%
\isa{{\isasymlbrakk}\isafree{sE}\ \isavar{{\isasymDelta}}\ \isavar{w}\ {\isacharparenleft}{\kern0pt}\isafree{tId}\ \isavar{X}\ \isavar{x}\ \isavar{y}{\isacharparenright}{\kern0pt}{\isacharsemicolon}{\kern0pt}\ \isafree{sT}\ \isavar{{\isasymDelta}}\ \isavar{X}{\isacharsemicolon}{\kern0pt}\ \isafree{sE}\ \isavar{{\isasymDelta}}\ \isavar{x}\ \isavar{X}{\isacharsemicolon}{\kern0pt}\ \isafree{sE}\ \isavar{{\isasymDelta}}\ \isavar{y}\ \isavar{X}{\isasymrbrakk}\ {\isasymLongrightarrow}\ \isafree{sEE}\ \isavar{{\isasymDelta}}\ \isavar{w}\ \isafree{tRefl}\ {\isacharparenleft}{\kern0pt}\isafree{tId}\ \isavar{X}\ \isavar{x}\ \isavar{y}{\isacharparenright}{\kern0pt}}%
}%
\SNIP{Hybrids-Paper-Statements:context:gcalc-sig-spine-0}{%
\isakeywordONE{context}\isamarkupfalse%
\ gcalc{\isacharunderscore}{\kern0pt}sig{\isacharunderscore}{\kern0pt}spine%
}%
\SNIP{Hybrids-Paper-Statements:thm:sat-gfix2-red-0}{%
\isakeywordONE{thm}\isamarkupfalse%
\ sat{\isacharunderscore}{\kern0pt}gfix{\isadigit{2}}{\isacharunderscore}{\kern0pt}red%
\isanewline%
}%
\SNIP{Hybrids-Paper-Statements:thm:sat-gfix2-red-1}{%
\isa{{\isasymlbrakk}\isafree{W}\ \isavar{B}{\isacharsemicolon}{\kern0pt}\ \isafree{W}\ \isavar{c}{\isacharsemicolon}{\kern0pt}\ \isafree{W}\ \isavar{e}{\isacharsemicolon}{\kern0pt}\ \isavar{{\isasymGamma}}\ {\isasymturnstile}\ \isaconst{gzms}\ {\isacharbrackleft}{\kern0pt}\isavar{e}{\isacharcomma}{\kern0pt}\ \isavar{c}{\isacharcomma}{\kern0pt}\ \isaconst{rga{\isachardot}{\kern0pt}trmGfix}\ {\isacharparenleft}{\kern0pt}\isactrlbold {\isasymlambda}\isavar{B}{\isacharparenright}{\kern0pt}{\isacharbrackright}{\kern0pt}\ {\isasymdownharpoonleft}\ \isavar{B}{\isasymrbrakk}\ {\isasymLongrightarrow}\ \isavar{{\isasymGamma}}\ {\isasymturnstile}\ \isaconst{rga{\isachardot}{\kern0pt}trmGfix}\ {\isacharparenleft}{\kern0pt}\isactrlbold {\isasymlambda}\isavar{B}{\isacharparenright}{\kern0pt}\ \isactrlbold {\isasymcdot}\ \isavar{c}\ \isactrlbold {\isasymcdot}\ \isavar{e}\isasep\isanewline%
}%
\SNIP{Hybrids-Paper-Statements:thm:sat-gfix2-red-2}{%
{\isasymlbrakk}\isafree{W}\ \isavar{B}{\isacharsemicolon}{\kern0pt}\ \isafree{W}\ \isavar{c}{\isacharsemicolon}{\kern0pt}\ \isafree{W}\ \isavar{e}{\isacharsemicolon}{\kern0pt}\ \isavar{{\isasymGamma}}\ {\isasymturnstile}\ \isaconst{rga{\isachardot}{\kern0pt}trmGfix}\ {\isacharparenleft}{\kern0pt}\isactrlbold {\isasymlambda}\isavar{B}{\isacharparenright}{\kern0pt}\ \isactrlbold {\isasymcdot}\ \isavar{c}\ \isactrlbold {\isasymcdot}\ \isavar{e}{\isasymrbrakk}\ {\isasymLongrightarrow}\ \isavar{{\isasymGamma}}\ {\isasymturnstile}\ \isaconst{gzms}\ {\isacharbrackleft}{\kern0pt}\isavar{e}{\isacharcomma}{\kern0pt}\ \isavar{c}{\isacharcomma}{\kern0pt}\ \isaconst{rga{\isachardot}{\kern0pt}trmGfix}\ {\isacharparenleft}{\kern0pt}\isactrlbold {\isasymlambda}\isavar{B}{\isacharparenright}{\kern0pt}{\isacharbrackright}{\kern0pt}\ {\isasymdownharpoonleft}\ \isavar{B}\isasep\isanewline%
}%
\SNIP{Hybrids-Paper-Statements:thm:sat-gfix2-red-3}{%
{\isasymlbrakk}\isafree{W}\ \isavar{B}{\isacharsemicolon}{\kern0pt}\ \isafree{W}\ \isavar{c}{\isacharsemicolon}{\kern0pt}\ \isafree{W}\ \isavar{e}{\isacharsemicolon}{\kern0pt}\ \isavar{{\isasymGamma}}\ {\isasymturnstile}\ \isactrlbold {\isasymnot}\isaconst{rga{\isachardot}{\kern0pt}trmGfix}\ {\isacharparenleft}{\kern0pt}\isactrlbold {\isasymlambda}\isavar{B}{\isacharparenright}{\kern0pt}\ \isactrlbold {\isasymcdot}\ \isavar{c}\ \isactrlbold {\isasymcdot}\ \isavar{e}{\isasymrbrakk}\ {\isasymLongrightarrow}\ \isavar{{\isasymGamma}}\ {\isasymturnstile}\ \isactrlbold {\isasymnot}\isaconst{gzms}\ {\isacharbrackleft}{\kern0pt}\isavar{e}{\isacharcomma}{\kern0pt}\ \isavar{c}{\isacharcomma}{\kern0pt}\ \isaconst{rga{\isachardot}{\kern0pt}trmGfix}\ {\isacharparenleft}{\kern0pt}\isactrlbold {\isasymlambda}\isavar{B}{\isacharparenright}{\kern0pt}{\isacharbrackright}{\kern0pt}\ {\isasymdownharpoonleft}\ \isavar{B}\isasep\isanewline%
}%
\SNIP{Hybrids-Paper-Statements:thm:sat-gfix2-red-4}{%
{\isasymlbrakk}\isafree{W}\ \isavar{B}{\isacharsemicolon}{\kern0pt}\ \isafree{W}\ \isavar{c}{\isacharsemicolon}{\kern0pt}\ \isafree{W}\ \isavar{e}{\isacharsemicolon}{\kern0pt}\ \isavar{{\isasymGamma}}\ {\isasymturnstile}\ \isactrlbold {\isasymnot}\isaconst{gzms}\ {\isacharbrackleft}{\kern0pt}\isavar{e}{\isacharcomma}{\kern0pt}\ \isavar{c}{\isacharcomma}{\kern0pt}\ \isaconst{rga{\isachardot}{\kern0pt}trmGfix}\ {\isacharparenleft}{\kern0pt}\isactrlbold {\isasymlambda}\isavar{B}{\isacharparenright}{\kern0pt}{\isacharbrackright}{\kern0pt}\ {\isasymdownharpoonleft}\ \isavar{B}{\isasymrbrakk}\ {\isasymLongrightarrow}\ \isavar{{\isasymGamma}}\ {\isasymturnstile}\ \isactrlbold {\isasymnot}\isaconst{rga{\isachardot}{\kern0pt}trmGfix}\ {\isacharparenleft}{\kern0pt}\isactrlbold {\isasymlambda}\isavar{B}{\isacharparenright}{\kern0pt}\ \isactrlbold {\isasymcdot}\ \isavar{c}\ \isactrlbold {\isasymcdot}\ \isavar{e}}%
}%
\SNIP{Hybrids-Paper-Statements:context:tc-gzf-0}{%
\isakeywordONE{context}\isamarkupfalse%
\ tc{\isacharunderscore}{\kern0pt}gzf%
}%
\SNIP{Hybrids-Paper-Statements:thm:tc-TOT-gzf-0}{%
\isakeywordONE{thm}\isamarkupfalse%
\ tc{\isacharunderscore}{\kern0pt}TOT{\isacharunderscore}{\kern0pt}gzf%
\isanewline%
}%
\SNIP{Hybrids-Paper-Statements:thm:tc-TOT-gzf-1}{%
\isa{{\isasymlbrakk}\isaconst{wfcW}\ {\isacharparenleft}{\kern0pt}\isaconst{tgz{\isachardot}{\kern0pt}wftx}\ \isaconst{gzE}{\isacharparenright}{\kern0pt}\ \isavar{{\isasymGamma}}{\isacharsemicolon}{\kern0pt}\ \isaconst{tgz{\isachardot}{\kern0pt}gzf{\isacharunderscore}{\kern0pt}ent}\ \isafree{gp}\ \isavar{{\isasymGamma}}\ {\isacharparenleft}{\kern0pt}\isaconst{tgz{\isachardot}{\kern0pt}gzS}\ \isavar{c}{\isacharparenright}{\kern0pt}{\isacharsemicolon}{\kern0pt}\ \isaconst{tgz{\isachardot}{\kern0pt}gzf{\isacharunderscore}{\kern0pt}ent}\ \isafree{gp}\ \isavar{{\isasymGamma}}\ {\isacharparenleft}{\kern0pt}\isaconst{tgz{\isachardot}{\kern0pt}gzS}\ \isavar{e}{\isacharparenright}{\kern0pt}{\isasymrbrakk}\ {\isasymLongrightarrow}\ \isaconst{tgz{\isachardot}{\kern0pt}gzf{\isacharunderscore}{\kern0pt}ent}\ \isafree{gp}\ \isavar{{\isasymGamma}}\ {\isacharparenleft}{\kern0pt}\isaconst{tgz{\isachardot}{\kern0pt}trmTypeBool}\ {\isacharparenleft}{\kern0pt}\isaconst{tgz{\isachardot}{\kern0pt}tcSat}\ \isavar{c}\ \isavar{e}{\isacharparenright}{\kern0pt}{\isacharparenright}{\kern0pt}}%
}%
\SNIP{Hybrids-Paper-Statements:context:sat-gzf+2-0}{%
\isakeywordONE{context}\isamarkupfalse%
\ sat{\isacharunderscore}{\kern0pt}gzf%
}%
\SNIP{Hybrids-Paper-Statements:thm:zsx-ax-W-0}{%
\isakeywordONE{thm}\isamarkupfalse%
\ zsx{\isacharunderscore}{\kern0pt}ax{\isacharunderscore}{\kern0pt}W%
\isanewline%
}%
\SNIP{Hybrids-Paper-Statements:thm:zsx-ax-W-1}{%
\isa{\isaconst{sgk{\isachardot}{\kern0pt}wftx}\ \isaconst{gzE}\ \isaconst{sgk{\isachardot}{\kern0pt}satx{\isacharunderscore}{\kern0pt}axIn}\isasep\isanewline%
}%
\SNIP{Hybrids-Paper-Statements:thm:zsx-ax-W-2}{%
\isaconst{sgk{\isachardot}{\kern0pt}wftx}\ \isaconst{gzE}\ \isaconst{sgk{\isachardot}{\kern0pt}satx{\isacharunderscore}{\kern0pt}axEq}\isasep\isanewline%
}%
\SNIP{Hybrids-Paper-Statements:thm:zsx-ax-W-3}{%
\isaconst{sgk{\isachardot}{\kern0pt}wftx}\ \isaconst{gzE}\ \isaconst{sgk{\isachardot}{\kern0pt}kst{\isachardot}{\kern0pt}satx{\isacharunderscore}{\kern0pt}axNeg}\isasep\isanewline%
}%
\SNIP{Hybrids-Paper-Statements:thm:zsx-ax-W-4}{%
\isaconst{sgk{\isachardot}{\kern0pt}wftx}\ \isaconst{gzE}\ \isaconst{sgk{\isachardot}{\kern0pt}kst{\isachardot}{\kern0pt}satx{\isacharunderscore}{\kern0pt}axOr}\isasep\isanewline%
}%
\SNIP{Hybrids-Paper-Statements:thm:zsx-ax-W-5}{%
\isaconst{sgk{\isachardot}{\kern0pt}wftx}\ \isaconst{gzE}\ \isaconst{sgk{\isachardot}{\kern0pt}kst{\isachardot}{\kern0pt}satx{\isacharunderscore}{\kern0pt}axAll}\isasep\isanewline%
}%
\SNIP{Hybrids-Paper-Statements:thm:zsx-ax-W-6}{%
\isaconst{sgk{\isachardot}{\kern0pt}wftx}\ \isaconst{gzE}\ \isaconst{sgk{\isachardot}{\kern0pt}satx{\isacharunderscore}{\kern0pt}axTarski}}%
}%
\SNIP{Hybrids-Paper-Statements:thm:zsx-ax-closed-0}{%
\isakeywordONE{thm}\isamarkupfalse%
\ zsx{\isacharunderscore}{\kern0pt}ax{\isacharunderscore}{\kern0pt}closed%
\isanewline%
}%
\SNIP{Hybrids-Paper-Statements:thm:zsx-ax-closed-1}{%
\isa{\isaconst{Syntax{\isacharunderscore}{\kern0pt}Term{\isachardot}{\kern0pt}closed}\ \isaconst{sgk{\isachardot}{\kern0pt}satx{\isacharunderscore}{\kern0pt}axIn}\isasep\isanewline%
}%
\SNIP{Hybrids-Paper-Statements:thm:zsx-ax-closed-2}{%
\isaconst{Syntax{\isacharunderscore}{\kern0pt}Term{\isachardot}{\kern0pt}closed}\ \isaconst{sgk{\isachardot}{\kern0pt}satx{\isacharunderscore}{\kern0pt}axEq}\isasep\isanewline%
}%
\SNIP{Hybrids-Paper-Statements:thm:zsx-ax-closed-3}{%
\isaconst{Syntax{\isacharunderscore}{\kern0pt}Term{\isachardot}{\kern0pt}closed}\ \isaconst{sgk{\isachardot}{\kern0pt}kst{\isachardot}{\kern0pt}satx{\isacharunderscore}{\kern0pt}axNeg}\isasep\isanewline%
}%
\SNIP{Hybrids-Paper-Statements:thm:zsx-ax-closed-4}{%
\isaconst{Syntax{\isacharunderscore}{\kern0pt}Term{\isachardot}{\kern0pt}closed}\ \isaconst{sgk{\isachardot}{\kern0pt}kst{\isachardot}{\kern0pt}satx{\isacharunderscore}{\kern0pt}axOr}\isasep\isanewline%
}%
\SNIP{Hybrids-Paper-Statements:thm:zsx-ax-closed-5}{%
\isaconst{Syntax{\isacharunderscore}{\kern0pt}Term{\isachardot}{\kern0pt}closed}\ \isaconst{sgk{\isachardot}{\kern0pt}kst{\isachardot}{\kern0pt}satx{\isacharunderscore}{\kern0pt}axAll}\isasep\isanewline%
}%
\SNIP{Hybrids-Paper-Statements:thm:zsx-ax-closed-6}{%
\isaconst{Syntax{\isacharunderscore}{\kern0pt}Term{\isachardot}{\kern0pt}closed}\ \isaconst{sgk{\isachardot}{\kern0pt}satx{\isacharunderscore}{\kern0pt}axTarski}}%
}%
\SNIP{Hybrids-Paper-Statements:context:sri-sound+5-0}{%
\isakeywordONE{context}\isamarkupfalse%
\ sri{\isacharunderscore}{\kern0pt}sound%
}%
\SNIP{Hybrids-Paper-Statements:thm:X-sound+1-0}{%
\isakeywordONE{thm}\isamarkupfalse%
\ X{\isacharunderscore}{\kern0pt}sound%
\isanewline%
}%
\SNIP{Hybrids-Paper-Statements:thm:X-sound+1-1}{%
\isa{{\isasymlbrakk}\isafree{X}\ \isavar{P}\ \isavar{H}\ \isavar{c}{\isacharsemicolon}{\kern0pt}\ \isaconst{kS{\isachardot}{\kern0pt}valid}\ \isavar{P}{\isacharsemicolon}{\kern0pt}\ {\isasymAnd}\isabound{H{\isacharprime}{\kern0pt}}\ \isabound{c{\isacharprime}{\kern0pt}}{\isachardot}{\kern0pt}\ {\isasymlbrakk}\isavar{P}\ {\isasymC}{\isasymlbrakk}\isabound{H{\isacharprime}{\kern0pt}}\ {\isasymturnstile}\ \isabound{c{\isacharprime}{\kern0pt}}{\isasymrbrakk}{\isacharsemicolon}{\kern0pt}\ \isaconst{wfcW}\ {\isacharparenleft}{\kern0pt}\isaconst{wftx}\ \isafree{E}{\isacharparenright}{\kern0pt}\ \isabound{H{\isacharprime}{\kern0pt}}{\isasymrbrakk}\ {\isasymLongrightarrow}\ \isaconst{sri{\isacharunderscore}{\kern0pt}owsjt}\ \isabound{H{\isacharprime}{\kern0pt}}\ \isabound{c{\isacharprime}{\kern0pt}}{\isacharsemicolon}{\kern0pt}\ \isaconst{wfcW}\ {\isacharparenleft}{\kern0pt}\isaconst{wftx}\ \isafree{E}{\isacharparenright}{\kern0pt}\ \isavar{H}{\isasymrbrakk}\ {\isasymLongrightarrow}\ \isaconst{sri{\isacharunderscore}{\kern0pt}owsjt}\ \isavar{H}\ \isavar{c}}%
}%
\SNIP{Hybrids-Paper-Statements:context:gml-fsig-0}{%
\isakeywordONE{context}\isamarkupfalse%
\ gml{\isacharunderscore}{\kern0pt}fsig%
}%
\SNIP{Hybrids-Paper-Statements:thm:gml-ElS+1-0}{%
\isakeywordONE{thm}\isamarkupfalse%
\ gml{\isacharunderscore}{\kern0pt}ElS%
\isanewline%
}%
\SNIP{Hybrids-Paper-Statements:thm:gml-ElS+1-1}{%
\isa{{\isasymlbrakk}\isaconst{gml{\isacharunderscore}{\kern0pt}El}\ \isavar{{\isasymGamma}}\ \isavar{a}\ \isavar{A}{\isacharsemicolon}{\kern0pt}\ \isaconst{gml{\isacharunderscore}{\kern0pt}ok}\ \isavar{{\isasymDelta}}\ \isavar{{\isasymtau}}\ \isavar{{\isasymGamma}}{\isasymrbrakk}\ {\isasymLongrightarrow}\ \isavar{{\isasymDelta}}\ {\isasymturnstile}\ \isafree{sS}\ {\isacharparenleft}{\kern0pt}\isavar{{\isasymtau}}\ {\isasymdownharpoonleft}\ \isaconst{gml{\isacharunderscore}{\kern0pt}tO}\ \isavar{a}{\isacharparenright}{\kern0pt}}%
}%
\SNIP{Hybrids-Paper-Statements:thm:gml-fam2-M+1-0}{%
\isakeywordONE{thm}\isamarkupfalse%
\ gml{\isacharunderscore}{\kern0pt}fam{\isadigit{2}}{\isacharunderscore}{\kern0pt}M%
\isanewline%
}%
\SNIP{Hybrids-Paper-Statements:thm:gml-fam2-M+1-1}{%
\isa{{\isasymlbrakk}\isaconst{gml{\isacharunderscore}{\kern0pt}El}\ {\isacharparenleft}{\kern0pt}\isavar{B}\ {\isacharhash}{\kern0pt}\ \isavar{A}\ {\isacharhash}{\kern0pt}\ \isavar{{\isasymGamma}}{\isacharparenright}{\kern0pt}\ \isavar{d}\ \isavar{D}{\isacharsemicolon}{\kern0pt}\ \isaconst{gml{\isacharunderscore}{\kern0pt}ok}\ \isavar{{\isasymDelta}}\ \isavar{{\isasymtau}}\ \isavar{{\isasymGamma}}{\isacharsemicolon}{\kern0pt}\ \isaconst{wfcW}\ \isafree{W}\ \isavar{{\isasymDelta}{\isacharprime}{\kern0pt}}{\isacharsemicolon}{\kern0pt}\ {\isasymAnd}\isabound{{\isasymphi}}{\isachardot}{\kern0pt}\ \isavar{{\isasymDelta}}\ {\isasymturnstile}\ \isabound{{\isasymphi}}\ {\isasymLongrightarrow}\ \isavar{{\isasymDelta}{\isacharprime}{\kern0pt}}\ {\isasymturnstile}\ \isabound{{\isasymphi}}{\isacharsemicolon}{\kern0pt}\ \isavar{{\isasymDelta}{\isacharprime}{\kern0pt}}\ {\isasymturnstile}\ \isafree{sS}\ \isavar{x}{\isacharsemicolon}{\kern0pt}\ \isavar{{\isasymDelta}{\isacharprime}{\kern0pt}}\ {\isasymturnstile}\ \isafree{sMem}\ \isavar{x}\ {\isacharparenleft}{\kern0pt}\isavar{{\isasymtau}}\ {\isasymdownharpoonleft}\ \isaconst{gml{\isacharunderscore}{\kern0pt}tT}\ \isavar{A}{\isacharparenright}{\kern0pt}{\isacharsemicolon}{\kern0pt}\ \isavar{{\isasymDelta}{\isacharprime}{\kern0pt}}\ {\isasymturnstile}\ \isafree{sS}\ \isavar{y}{\isacharsemicolon}{\kern0pt}\ \isavar{{\isasymDelta}{\isacharprime}{\kern0pt}}\ {\isasymturnstile}\ \isafree{sMem}\ \isavar{y}\ {\isacharparenleft}{\kern0pt}\isaconst{bsub}\ \isavar{x}\ {\isacharparenleft}{\kern0pt}\isaconst{subf{\isacharunderscore}{\kern0pt}lift}\ {\isadigit{0}}\ {\isacharparenleft}{\kern0pt}\isaconst{Suc}\ {\isadigit{0}}{\isacharparenright}{\kern0pt}\ \isavar{{\isasymtau}}\ {\isasymdownharpoonleft}\ \isaconst{gml{\isacharunderscore}{\kern0pt}tT}\ \isavar{B}{\isacharparenright}{\kern0pt}{\isacharparenright}{\kern0pt}{\isasymrbrakk}\ {\isasymLongrightarrow}\ \isavar{{\isasymDelta}{\isacharprime}{\kern0pt}}\ {\isasymturnstile}\ \isafree{sMem}\ {\isacharparenleft}{\kern0pt}\isaconst{gml{\isacharunderscore}{\kern0pt}s{\isadigit{2}}}\ {\isacharparenleft}{\kern0pt}\isaconst{subf{\isacharunderscore}{\kern0pt}lift}\ {\isadigit{0}}\ {\isacharparenleft}{\kern0pt}\isaconst{Suc}\ {\isacharparenleft}{\kern0pt}\isaconst{Suc}\ {\isadigit{0}}{\isacharparenright}{\kern0pt}{\isacharparenright}{\kern0pt}\ \isavar{{\isasymtau}}\ {\isasymdownharpoonleft}\ \isaconst{gml{\isacharunderscore}{\kern0pt}tO}\ \isavar{d}{\isacharparenright}{\kern0pt}\ \isavar{x}\ \isavar{y}{\isacharparenright}{\kern0pt}\ {\isacharparenleft}{\kern0pt}\isaconst{case{\isacharunderscore}{\kern0pt}nat}\ \isavar{y}\ {\isacharparenleft}{\kern0pt}\isaconst{case{\isacharunderscore}{\kern0pt}nat}\ \isavar{x}\ \isavar{{\isasymtau}}{\isacharparenright}{\kern0pt}\ {\isasymdownharpoonleft}\ \isaconst{gml{\isacharunderscore}{\kern0pt}tT}\ \isavar{D}{\isacharparenright}{\kern0pt}}%
}%
\SNIP{Hybrids-Paper-Statements:thm:gml-famT-Eq+1-0}{%
\isakeywordONE{thm}\isamarkupfalse%
\ gml{\isacharunderscore}{\kern0pt}famT{\isacharunderscore}{\kern0pt}Eq%
\isanewline%
}%
\SNIP{Hybrids-Paper-Statements:thm:gml-famT-Eq+1-1}{%
\isa{{\isasymlbrakk}\isaconst{gml{\isacharunderscore}{\kern0pt}TyEq}\ {\isacharparenleft}{\kern0pt}\isavar{A}\ {\isacharhash}{\kern0pt}\ \isavar{{\isasymGamma}}{\isacharparenright}{\kern0pt}\ \isavar{B}\ \isavar{B{\isacharprime}{\kern0pt}}{\isacharsemicolon}{\kern0pt}\ \isaconst{gml{\isacharunderscore}{\kern0pt}ok}\ \isavar{{\isasymDelta}}\ \isavar{{\isasymtau}}\ \isavar{{\isasymGamma}}{\isacharsemicolon}{\kern0pt}\ \isaconst{wfcW}\ \isafree{W}\ \isavar{{\isasymDelta}{\isacharprime}{\kern0pt}}{\isacharsemicolon}{\kern0pt}\ {\isasymAnd}\isabound{{\isasymphi}}{\isachardot}{\kern0pt}\ \isavar{{\isasymDelta}}\ {\isasymturnstile}\ \isabound{{\isasymphi}}\ {\isasymLongrightarrow}\ \isavar{{\isasymDelta}{\isacharprime}{\kern0pt}}\ {\isasymturnstile}\ \isabound{{\isasymphi}}{\isacharsemicolon}{\kern0pt}\ \isavar{{\isasymDelta}{\isacharprime}{\kern0pt}}\ {\isasymturnstile}\ \isafree{sS}\ \isavar{x}{\isacharsemicolon}{\kern0pt}\ \isavar{{\isasymDelta}{\isacharprime}{\kern0pt}}\ {\isasymturnstile}\ \isafree{sMem}\ \isavar{x}\ {\isacharparenleft}{\kern0pt}\isavar{{\isasymtau}}\ {\isasymdownharpoonleft}\ \isaconst{gml{\isacharunderscore}{\kern0pt}tT}\ \isavar{A}{\isacharparenright}{\kern0pt}{\isasymrbrakk}\ {\isasymLongrightarrow}\ \isavar{{\isasymDelta}{\isacharprime}{\kern0pt}}\ {\isasymturnstile}\ \isafree{sEq}\ {\isacharparenleft}{\kern0pt}\isaconst{bsub}\ \isavar{x}\ {\isacharparenleft}{\kern0pt}\isaconst{subf{\isacharunderscore}{\kern0pt}lift}\ {\isadigit{0}}\ {\isacharparenleft}{\kern0pt}\isaconst{Suc}\ {\isadigit{0}}{\isacharparenright}{\kern0pt}\ \isavar{{\isasymtau}}\ {\isasymdownharpoonleft}\ \isaconst{gml{\isacharunderscore}{\kern0pt}tT}\ \isavar{B}{\isacharparenright}{\kern0pt}{\isacharparenright}{\kern0pt}\ {\isacharparenleft}{\kern0pt}\isaconst{bsub}\ \isavar{x}\ {\isacharparenleft}{\kern0pt}\isaconst{subf{\isacharunderscore}{\kern0pt}lift}\ {\isadigit{0}}\ {\isacharparenleft}{\kern0pt}\isaconst{Suc}\ {\isadigit{0}}{\isacharparenright}{\kern0pt}\ \isavar{{\isasymtau}}\ {\isasymdownharpoonleft}\ \isaconst{gml{\isacharunderscore}{\kern0pt}tT}\ \isavar{B{\isacharprime}{\kern0pt}}{\isacharparenright}{\kern0pt}{\isacharparenright}{\kern0pt}}%
}%
\SNIP{Hybrids-Paper-Statements:thm:gml-fam-Eq+1-0}{%
\isakeywordONE{thm}\isamarkupfalse%
\ gml{\isacharunderscore}{\kern0pt}fam{\isacharunderscore}{\kern0pt}Eq%
\isanewline%
}%
\SNIP{Hybrids-Paper-Statements:thm:gml-fam-Eq+1-1}{%
\isa{{\isasymlbrakk}\isaconst{gml{\isacharunderscore}{\kern0pt}ElEq}\ {\isacharparenleft}{\kern0pt}\isavar{A}\ {\isacharhash}{\kern0pt}\ \isavar{{\isasymGamma}}{\isacharparenright}{\kern0pt}\ \isavar{b}\ \isavar{b{\isacharprime}{\kern0pt}}\ \isavar{B}{\isacharsemicolon}{\kern0pt}\ \isaconst{gml{\isacharunderscore}{\kern0pt}ok}\ \isavar{{\isasymDelta}}\ \isavar{{\isasymtau}}\ \isavar{{\isasymGamma}}{\isacharsemicolon}{\kern0pt}\ \isaconst{wfcW}\ \isafree{W}\ \isavar{{\isasymDelta}{\isacharprime}{\kern0pt}}{\isacharsemicolon}{\kern0pt}\ {\isasymAnd}\isabound{{\isasymphi}}{\isachardot}{\kern0pt}\ \isavar{{\isasymDelta}}\ {\isasymturnstile}\ \isabound{{\isasymphi}}\ {\isasymLongrightarrow}\ \isavar{{\isasymDelta}{\isacharprime}{\kern0pt}}\ {\isasymturnstile}\ \isabound{{\isasymphi}}{\isacharsemicolon}{\kern0pt}\ \isavar{{\isasymDelta}{\isacharprime}{\kern0pt}}\ {\isasymturnstile}\ \isafree{sS}\ \isavar{x}{\isacharsemicolon}{\kern0pt}\ \isavar{{\isasymDelta}{\isacharprime}{\kern0pt}}\ {\isasymturnstile}\ \isafree{sMem}\ \isavar{x}\ {\isacharparenleft}{\kern0pt}\isavar{{\isasymtau}}\ {\isasymdownharpoonleft}\ \isaconst{gml{\isacharunderscore}{\kern0pt}tT}\ \isavar{A}{\isacharparenright}{\kern0pt}{\isasymrbrakk}\ {\isasymLongrightarrow}\ \isavar{{\isasymDelta}{\isacharprime}{\kern0pt}}\ {\isasymturnstile}\ \isafree{sEq}\ {\isacharparenleft}{\kern0pt}\isaconst{bsub}\ \isavar{x}\ {\isacharparenleft}{\kern0pt}\isaconst{subf{\isacharunderscore}{\kern0pt}lift}\ {\isadigit{0}}\ {\isacharparenleft}{\kern0pt}\isaconst{Suc}\ {\isadigit{0}}{\isacharparenright}{\kern0pt}\ \isavar{{\isasymtau}}\ {\isasymdownharpoonleft}\ \isaconst{gml{\isacharunderscore}{\kern0pt}tO}\ \isavar{b}{\isacharparenright}{\kern0pt}{\isacharparenright}{\kern0pt}\ {\isacharparenleft}{\kern0pt}\isaconst{bsub}\ \isavar{x}\ {\isacharparenleft}{\kern0pt}\isaconst{subf{\isacharunderscore}{\kern0pt}lift}\ {\isadigit{0}}\ {\isacharparenleft}{\kern0pt}\isaconst{Suc}\ {\isadigit{0}}{\isacharparenright}{\kern0pt}\ \isavar{{\isasymtau}}\ {\isasymdownharpoonleft}\ \isaconst{gml{\isacharunderscore}{\kern0pt}tO}\ \isavar{b{\isacharprime}{\kern0pt}}{\isacharparenright}{\kern0pt}{\isacharparenright}{\kern0pt}}%
}%
\SNIP{Hybrids-Paper-Statements:thm:gml-fam-M+1-0}{%
\isakeywordONE{thm}\isamarkupfalse%
\ gml{\isacharunderscore}{\kern0pt}fam{\isacharunderscore}{\kern0pt}M%
\isanewline%
}%
\SNIP{Hybrids-Paper-Statements:thm:gml-fam-M+1-1}{%
\isa{{\isasymlbrakk}\isaconst{gml{\isacharunderscore}{\kern0pt}El}\ {\isacharparenleft}{\kern0pt}\isavar{A}\ {\isacharhash}{\kern0pt}\ \isavar{{\isasymGamma}}{\isacharparenright}{\kern0pt}\ \isavar{b}\ \isavar{B}{\isacharsemicolon}{\kern0pt}\ \isaconst{gml{\isacharunderscore}{\kern0pt}ok}\ \isavar{{\isasymDelta}}\ \isavar{{\isasymtau}}\ \isavar{{\isasymGamma}}{\isacharsemicolon}{\kern0pt}\ \isaconst{wfcW}\ \isafree{W}\ \isavar{{\isasymDelta}{\isacharprime}{\kern0pt}}{\isacharsemicolon}{\kern0pt}\ {\isasymAnd}\isabound{{\isasymphi}}{\isachardot}{\kern0pt}\ \isavar{{\isasymDelta}}\ {\isasymturnstile}\ \isabound{{\isasymphi}}\ {\isasymLongrightarrow}\ \isavar{{\isasymDelta}{\isacharprime}{\kern0pt}}\ {\isasymturnstile}\ \isabound{{\isasymphi}}{\isacharsemicolon}{\kern0pt}\ \isavar{{\isasymDelta}{\isacharprime}{\kern0pt}}\ {\isasymturnstile}\ \isafree{sS}\ \isavar{x}{\isacharsemicolon}{\kern0pt}\ \isavar{{\isasymDelta}{\isacharprime}{\kern0pt}}\ {\isasymturnstile}\ \isafree{sMem}\ \isavar{x}\ {\isacharparenleft}{\kern0pt}\isavar{{\isasymtau}}\ {\isasymdownharpoonleft}\ \isaconst{gml{\isacharunderscore}{\kern0pt}tT}\ \isavar{A}{\isacharparenright}{\kern0pt}{\isasymrbrakk}\ {\isasymLongrightarrow}\ \isavar{{\isasymDelta}{\isacharprime}{\kern0pt}}\ {\isasymturnstile}\ \isafree{sMem}\ {\isacharparenleft}{\kern0pt}\isaconst{bsub}\ \isavar{x}\ {\isacharparenleft}{\kern0pt}\isaconst{subf{\isacharunderscore}{\kern0pt}lift}\ {\isadigit{0}}\ {\isacharparenleft}{\kern0pt}\isaconst{Suc}\ {\isadigit{0}}{\isacharparenright}{\kern0pt}\ \isavar{{\isasymtau}}\ {\isasymdownharpoonleft}\ \isaconst{gml{\isacharunderscore}{\kern0pt}tO}\ \isavar{b}{\isacharparenright}{\kern0pt}{\isacharparenright}{\kern0pt}\ {\isacharparenleft}{\kern0pt}\isaconst{bsub}\ \isavar{x}\ {\isacharparenleft}{\kern0pt}\isaconst{subf{\isacharunderscore}{\kern0pt}lift}\ {\isadigit{0}}\ {\isacharparenleft}{\kern0pt}\isaconst{Suc}\ {\isadigit{0}}{\isacharparenright}{\kern0pt}\ \isavar{{\isasymtau}}\ {\isasymdownharpoonleft}\ \isaconst{gml{\isacharunderscore}{\kern0pt}tT}\ \isavar{B}{\isacharparenright}{\kern0pt}{\isacharparenright}{\kern0pt}}%
}%
\SNIP{Hybrids-Paper-Statements:thm:gml-fam-S+1-0}{%
\isakeywordONE{thm}\isamarkupfalse%
\ gml{\isacharunderscore}{\kern0pt}fam{\isacharunderscore}{\kern0pt}S%
\isanewline%
}%
\SNIP{Hybrids-Paper-Statements:thm:gml-fam-S+1-1}{%
\isa{{\isasymlbrakk}\isaconst{gml{\isacharunderscore}{\kern0pt}Ty}\ {\isacharparenleft}{\kern0pt}\isavar{A}\ {\isacharhash}{\kern0pt}\ \isavar{{\isasymGamma}}{\isacharparenright}{\kern0pt}\ \isavar{B}{\isacharsemicolon}{\kern0pt}\ \isaconst{gml{\isacharunderscore}{\kern0pt}ok}\ \isavar{{\isasymDelta}}\ \isavar{{\isasymtau}}\ \isavar{{\isasymGamma}}{\isacharsemicolon}{\kern0pt}\ \isaconst{wfcW}\ \isafree{W}\ \isavar{{\isasymDelta}{\isacharprime}{\kern0pt}}{\isacharsemicolon}{\kern0pt}\ {\isasymAnd}\isabound{{\isasymphi}}{\isachardot}{\kern0pt}\ \isavar{{\isasymDelta}}\ {\isasymturnstile}\ \isabound{{\isasymphi}}\ {\isasymLongrightarrow}\ \isavar{{\isasymDelta}{\isacharprime}{\kern0pt}}\ {\isasymturnstile}\ \isabound{{\isasymphi}}{\isacharsemicolon}{\kern0pt}\ \isavar{{\isasymDelta}{\isacharprime}{\kern0pt}}\ {\isasymturnstile}\ \isafree{sS}\ \isavar{x}{\isacharsemicolon}{\kern0pt}\ \isavar{{\isasymDelta}{\isacharprime}{\kern0pt}}\ {\isasymturnstile}\ \isafree{sMem}\ \isavar{x}\ {\isacharparenleft}{\kern0pt}\isavar{{\isasymtau}}\ {\isasymdownharpoonleft}\ \isaconst{gml{\isacharunderscore}{\kern0pt}tT}\ \isavar{A}{\isacharparenright}{\kern0pt}{\isasymrbrakk}\ {\isasymLongrightarrow}\ \isavar{{\isasymDelta}{\isacharprime}{\kern0pt}}\ {\isasymturnstile}\ \isafree{sS}\ {\isacharparenleft}{\kern0pt}\isaconst{bsub}\ \isavar{x}\ {\isacharparenleft}{\kern0pt}\isaconst{subf{\isacharunderscore}{\kern0pt}lift}\ {\isadigit{0}}\ {\isacharparenleft}{\kern0pt}\isaconst{Suc}\ {\isadigit{0}}{\isacharparenright}{\kern0pt}\ \isavar{{\isasymtau}}\ {\isasymdownharpoonleft}\ \isaconst{gml{\isacharunderscore}{\kern0pt}tT}\ \isavar{B}{\isacharparenright}{\kern0pt}{\isacharparenright}{\kern0pt}}%
}%
\SNIP{Hybrids-Paper-Statements:thm:gml-inst-eq+1-0}{%
\isakeywordONE{thm}\isamarkupfalse%
\ gml{\isacharunderscore}{\kern0pt}inst{\isacharunderscore}{\kern0pt}eq%
\isanewline%
}%
\SNIP{Hybrids-Paper-Statements:thm:gml-inst-eq+1-1}{%
\isa{\isavar{{\isasymtau}}\ {\isasymdownharpoonleft}\ \isaconst{gml{\isacharunderscore}{\kern0pt}tT}\ {\isacharparenleft}{\kern0pt}\isaconst{gml{\isacharunderscore}{\kern0pt}instT}\ \isavar{a}\ \isavar{B}{\isacharparenright}{\kern0pt}\ {\isacharequal}{\kern0pt}\ \isaconst{bsub}\ {\isacharparenleft}{\kern0pt}\isavar{{\isasymtau}}\ {\isasymdownharpoonleft}\ \isaconst{gml{\isacharunderscore}{\kern0pt}tO}\ \isavar{a}{\isacharparenright}{\kern0pt}\ {\isacharparenleft}{\kern0pt}\isaconst{subf{\isacharunderscore}{\kern0pt}lift}\ {\isadigit{0}}\ {\isacharparenleft}{\kern0pt}\isaconst{Suc}\ {\isadigit{0}}{\isacharparenright}{\kern0pt}\ \isavar{{\isasymtau}}\ {\isasymdownharpoonleft}\ \isaconst{gml{\isacharunderscore}{\kern0pt}tT}\ \isavar{B}{\isacharparenright}{\kern0pt}\isasep\isanewline%
}%
\SNIP{Hybrids-Paper-Statements:thm:gml-inst-eq+1-2}{%
\isavar{{\isasymtau}}\ {\isasymdownharpoonleft}\ \isaconst{gml{\isacharunderscore}{\kern0pt}tO}\ {\isacharparenleft}{\kern0pt}\isaconst{gml{\isacharunderscore}{\kern0pt}instO}\ \isavar{a}\ \isavar{b}{\isacharparenright}{\kern0pt}\ {\isacharequal}{\kern0pt}\ \isaconst{bsub}\ {\isacharparenleft}{\kern0pt}\isavar{{\isasymtau}}\ {\isasymdownharpoonleft}\ \isaconst{gml{\isacharunderscore}{\kern0pt}tO}\ \isavar{a}{\isacharparenright}{\kern0pt}\ {\isacharparenleft}{\kern0pt}\isaconst{subf{\isacharunderscore}{\kern0pt}lift}\ {\isadigit{0}}\ {\isacharparenleft}{\kern0pt}\isaconst{Suc}\ {\isadigit{0}}{\isacharparenright}{\kern0pt}\ \isavar{{\isasymtau}}\ {\isasymdownharpoonleft}\ \isaconst{gml{\isacharunderscore}{\kern0pt}tO}\ \isavar{b}{\isacharparenright}{\kern0pt}}%
}%
\SNIP{Hybrids-Paper-Statements:thm:gml-inst-eq'+1-0}{%
\isakeywordONE{thm}\isamarkupfalse%
\ gml{\isacharunderscore}{\kern0pt}inst{\isacharunderscore}{\kern0pt}eq{\isacharprime}{\kern0pt}%
\isanewline%
}%
\SNIP{Hybrids-Paper-Statements:thm:gml-inst-eq'+1-1}{%
\isa{\isavar{{\isasymtau}}\ {\isasymdownharpoonleft}\ \isaconst{gml{\isacharunderscore}{\kern0pt}tT}\ {\isacharparenleft}{\kern0pt}\isaconst{gml{\isacharunderscore}{\kern0pt}instT}\ \isavar{a}\ \isavar{B}{\isacharparenright}{\kern0pt}\ {\isacharequal}{\kern0pt}\ \isaconst{case{\isacharunderscore}{\kern0pt}nat}\ {\isacharparenleft}{\kern0pt}\isavar{{\isasymtau}}\ {\isasymdownharpoonleft}\ \isaconst{gml{\isacharunderscore}{\kern0pt}tO}\ \isavar{a}{\isacharparenright}{\kern0pt}\ \isavar{{\isasymtau}}\ {\isasymdownharpoonleft}\ \isaconst{gml{\isacharunderscore}{\kern0pt}tT}\ \isavar{B}\isasep\isanewline%
}%
\SNIP{Hybrids-Paper-Statements:thm:gml-inst-eq'+1-2}{%
\isavar{{\isasymtau}}\ {\isasymdownharpoonleft}\ \isaconst{gml{\isacharunderscore}{\kern0pt}tO}\ {\isacharparenleft}{\kern0pt}\isaconst{gml{\isacharunderscore}{\kern0pt}instO}\ \isavar{a}\ \isavar{b}{\isacharparenright}{\kern0pt}\ {\isacharequal}{\kern0pt}\ \isaconst{case{\isacharunderscore}{\kern0pt}nat}\ {\isacharparenleft}{\kern0pt}\isavar{{\isasymtau}}\ {\isasymdownharpoonleft}\ \isaconst{gml{\isacharunderscore}{\kern0pt}tO}\ \isavar{a}{\isacharparenright}{\kern0pt}\ \isavar{{\isasymtau}}\ {\isasymdownharpoonleft}\ \isaconst{gml{\isacharunderscore}{\kern0pt}tO}\ \isavar{b}}%
}%
\SNIP{Hybrids-Paper-Statements:thm:gml-ok-Wsl+1-0}{%
\isakeywordONE{thm}\isamarkupfalse%
\ gml{\isacharunderscore}{\kern0pt}ok{\isacharunderscore}{\kern0pt}Wsl%
\isanewline%
}%
\SNIP{Hybrids-Paper-Statements:thm:gml-ok-Wsl+1-1}{%
\isa{\isaconst{gml{\isacharunderscore}{\kern0pt}ok}\ \isavar{{\isasymDelta}}\ \isavar{{\isasymtau}}\ \isavar{{\isasymGamma}}\ {\isasymLongrightarrow}\ \isafree{W}\ {\isacharparenleft}{\kern0pt}\isaconst{subf{\isacharunderscore}{\kern0pt}lift}\ {\isadigit{0}}\ {\isacharparenleft}{\kern0pt}\isaconst{Suc}\ {\isadigit{0}}{\isacharparenright}{\kern0pt}\ \isavar{{\isasymtau}}\ {\isasymdownharpoonleft}\ \isaconst{gml{\isacharunderscore}{\kern0pt}tT}\ \isavar{A}{\isacharparenright}{\kern0pt}\isasep\isanewline%
}%
\SNIP{Hybrids-Paper-Statements:thm:gml-ok-Wsl+1-2}{%
\isaconst{gml{\isacharunderscore}{\kern0pt}ok}\ \isavar{{\isasymDelta}}\ \isavar{{\isasymtau}}\ \isavar{{\isasymGamma}}\ {\isasymLongrightarrow}\ \isafree{W}\ {\isacharparenleft}{\kern0pt}\isaconst{subf{\isacharunderscore}{\kern0pt}lift}\ {\isadigit{0}}\ {\isacharparenleft}{\kern0pt}\isaconst{Suc}\ {\isadigit{0}}{\isacharparenright}{\kern0pt}\ \isavar{{\isasymtau}}\ {\isasymdownharpoonleft}\ \isaconst{gml{\isacharunderscore}{\kern0pt}tO}\ \isavar{a}{\isacharparenright}{\kern0pt}}%
}%
\SNIP{Hybrids-Paper-Statements:thm:gml-ok-ext+1-0}{%
\isakeywordONE{thm}\isamarkupfalse%
\ gml{\isacharunderscore}{\kern0pt}ok{\isacharunderscore}{\kern0pt}ext%
\isanewline%
}%
\SNIP{Hybrids-Paper-Statements:thm:gml-ok-ext+1-1}{%
\isa{{\isasymlbrakk}\isaconst{gml{\isacharunderscore}{\kern0pt}ok}\ \isavar{{\isasymDelta}}\ \isavar{{\isasymtau}}\ \isavar{{\isasymGamma}}{\isacharsemicolon}{\kern0pt}\ \isaconst{wfcW}\ \isafree{W}\ \isavar{{\isasymDelta}{\isacharprime}{\kern0pt}}{\isacharsemicolon}{\kern0pt}\ {\isasymAnd}\isabound{{\isasymphi}}{\isachardot}{\kern0pt}\ \isavar{{\isasymDelta}}\ {\isasymturnstile}\ \isabound{{\isasymphi}}\ {\isasymLongrightarrow}\ \isavar{{\isasymDelta}{\isacharprime}{\kern0pt}}\ {\isasymturnstile}\ \isabound{{\isasymphi}}{\isacharsemicolon}{\kern0pt}\ \isavar{{\isasymDelta}{\isacharprime}{\kern0pt}}\ {\isasymturnstile}\ \isafree{sS}\ \isavar{x}{\isacharsemicolon}{\kern0pt}\ \isavar{{\isasymDelta}{\isacharprime}{\kern0pt}}\ {\isasymturnstile}\ \isafree{sMem}\ \isavar{x}\ {\isacharparenleft}{\kern0pt}\isavar{{\isasymtau}}\ {\isasymdownharpoonleft}\ \isaconst{gml{\isacharunderscore}{\kern0pt}tT}\ \isavar{A}{\isacharparenright}{\kern0pt}{\isasymrbrakk}\ {\isasymLongrightarrow}\ \isaconst{gml{\isacharunderscore}{\kern0pt}ok}\ \isavar{{\isasymDelta}{\isacharprime}{\kern0pt}}\ {\isacharparenleft}{\kern0pt}\isaconst{case{\isacharunderscore}{\kern0pt}nat}\ \isavar{x}\ \isavar{{\isasymtau}}{\isacharparenright}{\kern0pt}\ {\isacharparenleft}{\kern0pt}\isavar{A}\ {\isacharhash}{\kern0pt}\ \isavar{{\isasymGamma}}{\isacharparenright}{\kern0pt}}%
}%
\SNIP{Hybrids-Paper-Statements:thm:gml-ok-hd+1-0}{%
\isakeywordONE{thm}\isamarkupfalse%
\ gml{\isacharunderscore}{\kern0pt}ok{\isacharunderscore}{\kern0pt}hd%
\isanewline%
}%
\SNIP{Hybrids-Paper-Statements:thm:gml-ok-hd+1-1}{%
\isa{\isaconst{gml{\isacharunderscore}{\kern0pt}ok}\ \isavar{{\isasymDelta}}\ \isavar{{\isasymtau}}\ {\isacharparenleft}{\kern0pt}\isavar{A}\ {\isacharhash}{\kern0pt}\ \isavar{{\isasymGamma}}{\isacharparenright}{\kern0pt}\ {\isasymLongrightarrow}\ \isavar{{\isasymDelta}}\ {\isasymturnstile}\ \isafree{sS}\ {\isacharparenleft}{\kern0pt}\isavar{{\isasymtau}}\ {\isadigit{0}}{\isacharparenright}{\kern0pt}\isasep\isanewline%
}%
\SNIP{Hybrids-Paper-Statements:thm:gml-ok-hd+1-2}{%
\isaconst{gml{\isacharunderscore}{\kern0pt}ok}\ \isavar{{\isasymDelta}}\ \isavar{{\isasymtau}}\ {\isacharparenleft}{\kern0pt}\isavar{A}\ {\isacharhash}{\kern0pt}\ \isavar{{\isasymGamma}}{\isacharparenright}{\kern0pt}\ {\isasymLongrightarrow}\ \isavar{{\isasymDelta}}\ {\isasymturnstile}\ \isafree{sMem}\ {\isacharparenleft}{\kern0pt}\isavar{{\isasymtau}}\ {\isadigit{0}}{\isacharparenright}{\kern0pt}\ {\isacharparenleft}{\kern0pt}{\isacharparenleft}{\kern0pt}{\isasymlambda}\isabound{i}{\isachardot}{\kern0pt}\ \isavar{{\isasymtau}}\ {\isacharparenleft}{\kern0pt}\isaconst{Suc}\ \isabound{i}{\isacharparenright}{\kern0pt}{\isacharparenright}{\kern0pt}\ {\isasymdownharpoonleft}\ \isaconst{gml{\isacharunderscore}{\kern0pt}tT}\ \isavar{A}{\isacharparenright}{\kern0pt}}%
}%
\SNIP{Hybrids-Paper-Statements:thm:gml-ok-inst+1-0}{%
\isakeywordONE{thm}\isamarkupfalse%
\ gml{\isacharunderscore}{\kern0pt}ok{\isacharunderscore}{\kern0pt}inst%
\isanewline%
}%
\SNIP{Hybrids-Paper-Statements:thm:gml-ok-inst+1-1}{%
\isa{{\isasymlbrakk}\isaconst{gml{\isacharunderscore}{\kern0pt}El}\ \isavar{{\isasymGamma}}\ \isavar{a}\ \isavar{A}{\isacharsemicolon}{\kern0pt}\ \isaconst{gml{\isacharunderscore}{\kern0pt}ok}\ \isavar{{\isasymDelta}}\ \isavar{{\isasymtau}}\ \isavar{{\isasymGamma}}{\isasymrbrakk}\ {\isasymLongrightarrow}\ \isaconst{gml{\isacharunderscore}{\kern0pt}ok}\ \isavar{{\isasymDelta}}\ {\isacharparenleft}{\kern0pt}\isaconst{case{\isacharunderscore}{\kern0pt}nat}\ {\isacharparenleft}{\kern0pt}\isavar{{\isasymtau}}\ {\isasymdownharpoonleft}\ \isaconst{gml{\isacharunderscore}{\kern0pt}tO}\ \isavar{a}{\isacharparenright}{\kern0pt}\ \isavar{{\isasymtau}}{\isacharparenright}{\kern0pt}\ {\isacharparenleft}{\kern0pt}\isavar{A}\ {\isacharhash}{\kern0pt}\ \isavar{{\isasymGamma}}{\isacharparenright}{\kern0pt}}%
}%
\SNIP{Hybrids-Paper-Statements:thm:gml-ok-tl+1-0}{%
\isakeywordONE{thm}\isamarkupfalse%
\ gml{\isacharunderscore}{\kern0pt}ok{\isacharunderscore}{\kern0pt}tl%
\isanewline%
}%
\SNIP{Hybrids-Paper-Statements:thm:gml-ok-tl+1-1}{%
\isa{\isaconst{gml{\isacharunderscore}{\kern0pt}ok}\ \isavar{{\isasymDelta}}\ \isavar{{\isasymtau}}\ {\isacharparenleft}{\kern0pt}\isavar{A}\ {\isacharhash}{\kern0pt}\ \isavar{{\isasymGamma}}{\isacharparenright}{\kern0pt}\ {\isasymLongrightarrow}\ \isaconst{gml{\isacharunderscore}{\kern0pt}ok}\ \isavar{{\isasymDelta}}\ {\isacharparenleft}{\kern0pt}{\isasymlambda}\isabound{i}{\isachardot}{\kern0pt}\ \isavar{{\isasymtau}}\ {\isacharparenleft}{\kern0pt}\isaconst{Suc}\ \isabound{i}{\isacharparenright}{\kern0pt}{\isacharparenright}{\kern0pt}\ \isavar{{\isasymGamma}}}%
}%
\SNIP{Hybrids-Paper-Statements:thm:gml-s-eqMorEl+1-0}{%
\isakeywordONE{thm}\isamarkupfalse%
\ gml{\isacharunderscore}{\kern0pt}s{\isacharunderscore}{\kern0pt}eqMorEl%
\isanewline%
}%
\SNIP{Hybrids-Paper-Statements:thm:gml-s-eqMorEl+1-1}{%
\isa{{\isasymlbrakk}\isaconst{gml{\isacharunderscore}{\kern0pt}El}\ \isavar{{\isasymGamma}}\ \isavar{b}\ \isavar{B}{\isacharsemicolon}{\kern0pt}\ \isavar{k}\ {\isasymle}\ \isaconst{length}\ \isavar{{\isasymGamma}}{\isacharsemicolon}{\kern0pt}\ \isaconst{gml{\isacharunderscore}{\kern0pt}Mor}\ \isavar{{\isasymDelta}}\ {\isacharparenleft}{\kern0pt}{\isasymlambda}\isabound{i}{\isachardot}{\kern0pt}\ \isavar{{\isasymsigma}}\ {\isacharparenleft}{\kern0pt}\isavar{k}\ {\isacharplus}{\kern0pt}\ \isabound{i}{\isacharparenright}{\kern0pt}{\isacharparenright}{\kern0pt}\ {\isacharparenleft}{\kern0pt}\isaconst{drop}\ \isavar{k}\ \isavar{{\isasymGamma}}{\isacharparenright}{\kern0pt}{\isacharsemicolon}{\kern0pt}\ {\isasymAnd}\isabound{i}{\isachardot}{\kern0pt}\ \isaconst{Suc}\ \isabound{i}\ {\isacharless}{\kern0pt}\ \isavar{k}\ {\isasymLongrightarrow}\ \isaconst{gml{\isacharunderscore}{\kern0pt}Ty}\ {\isacharparenleft}{\kern0pt}\isaconst{drop}\ {\isacharparenleft}{\kern0pt}\isaconst{Suc}\ \isabound{i}{\isacharparenright}{\kern0pt}\ \isavar{{\isasymGamma}}{\isacharparenright}{\kern0pt}\ {\isacharparenleft}{\kern0pt}\isavar{{\isasymGamma}}\ {\isacharbang}{\kern0pt}\ \isabound{i}{\isacharparenright}{\kern0pt}{\isacharsemicolon}{\kern0pt}\ {\isasymAnd}\isabound{i}{\isachardot}{\kern0pt}\ \isabound{i}\ {\isacharless}{\kern0pt}\ \isavar{k}\ {\isasymLongrightarrow}\ \isaconst{gml{\isacharunderscore}{\kern0pt}ElEq}\ \isavar{{\isasymDelta}}\ {\isacharparenleft}{\kern0pt}\isavar{{\isasymsigma}}\ \isabound{i}{\isacharparenright}{\kern0pt}\ {\isacharparenleft}{\kern0pt}\isavar{{\isasymsigma}{\isacharprime}{\kern0pt}}\ \isabound{i}{\isacharparenright}{\kern0pt}\ {\isacharparenleft}{\kern0pt}\isaconst{gml{\isacharunderscore}{\kern0pt}subT}\ {\isacharparenleft}{\kern0pt}{\isasymlambda}\isabound{j}{\isachardot}{\kern0pt}\ \isavar{{\isasymsigma}}\ {\isacharparenleft}{\kern0pt}\isaconst{Suc}\ {\isacharparenleft}{\kern0pt}\isabound{i}\ {\isacharplus}{\kern0pt}\ \isabound{j}{\isacharparenright}{\kern0pt}{\isacharparenright}{\kern0pt}{\isacharparenright}{\kern0pt}\ {\isacharparenleft}{\kern0pt}\isavar{{\isasymGamma}}\ {\isacharbang}{\kern0pt}\ \isabound{i}{\isacharparenright}{\kern0pt}{\isacharparenright}{\kern0pt}{\isacharsemicolon}{\kern0pt}\ {\isasymAnd}\isabound{i}{\isachardot}{\kern0pt}\ \isavar{k}\ {\isasymle}\ \isabound{i}\ {\isasymLongrightarrow}\ \isavar{{\isasymsigma}{\isacharprime}{\kern0pt}}\ \isabound{i}\ {\isacharequal}{\kern0pt}\ \isavar{{\isasymsigma}}\ \isabound{i}{\isasymrbrakk}\ {\isasymLongrightarrow}\ \isaconst{gml{\isacharunderscore}{\kern0pt}ElEq}\ \isavar{{\isasymDelta}}\ {\isacharparenleft}{\kern0pt}\isaconst{gml{\isacharunderscore}{\kern0pt}subO}\ \isavar{{\isasymsigma}}\ \isavar{b}{\isacharparenright}{\kern0pt}\ {\isacharparenleft}{\kern0pt}\isaconst{gml{\isacharunderscore}{\kern0pt}subO}\ \isavar{{\isasymsigma}{\isacharprime}{\kern0pt}}\ \isavar{b}{\isacharparenright}{\kern0pt}\ {\isacharparenleft}{\kern0pt}\isaconst{gml{\isacharunderscore}{\kern0pt}subT}\ \isavar{{\isasymsigma}}\ \isavar{B}{\isacharparenright}{\kern0pt}}%
}%
\SNIP{Hybrids-Paper-Statements:thm:gml-s-hyp+1-0}{%
\isakeywordONE{thm}\isamarkupfalse%
\ gml{\isacharunderscore}{\kern0pt}s{\isacharunderscore}{\kern0pt}hyp%
\isanewline%
}%
\SNIP{Hybrids-Paper-Statements:thm:gml-s-hyp+1-1}{%
\isa{\isaconst{gml{\isacharunderscore}{\kern0pt}Ty}\ \isavar{{\isasymGamma}}\ \isavar{A}\ {\isasymLongrightarrow}\ \isaconst{gml{\isacharunderscore}{\kern0pt}El}\ {\isacharparenleft}{\kern0pt}\isavar{A}\ {\isacharhash}{\kern0pt}\ \isavar{{\isasymGamma}}{\isacharparenright}{\kern0pt}\ {\isacharparenleft}{\kern0pt}\isaconst{gmlV}\ {\isadigit{0}}{\isacharparenright}{\kern0pt}\ {\isacharparenleft}{\kern0pt}\isaconst{gml{\isacharunderscore}{\kern0pt}liftT}\ \isavar{A}{\isacharparenright}{\kern0pt}}%
}%
\SNIP{Hybrids-Paper-Statements:context:gml-fpi-0}{%
\isakeywordONE{context}\isamarkupfalse%
\ gml{\isacharunderscore}{\kern0pt}fpi%
}%
\SNIP{Hybrids-Paper-Statements:thm:gml-s-appE+1-0}{%
\isakeywordONE{thm}\isamarkupfalse%
\ gml{\isacharunderscore}{\kern0pt}s{\isacharunderscore}{\kern0pt}appE%
\isanewline%
}%
\SNIP{Hybrids-Paper-Statements:thm:gml-s-appE+1-1}{%
\isa{{\isasymlbrakk}\isaconst{gml{\isacharunderscore}{\kern0pt}Ty}\ {\isacharparenleft}{\kern0pt}\isavar{A}\ {\isacharhash}{\kern0pt}\ \isavar{{\isasymGamma}}{\isacharparenright}{\kern0pt}\ \isavar{B}{\isacharsemicolon}{\kern0pt}\ \isaconst{gml{\isacharunderscore}{\kern0pt}El}\ \isavar{{\isasymGamma}}\ \isavar{f}\ {\isacharparenleft}{\kern0pt}\isaconst{gmlPi}\ \isavar{A}\ \isavar{B}{\isacharparenright}{\kern0pt}{\isacharsemicolon}{\kern0pt}\ \isaconst{gml{\isacharunderscore}{\kern0pt}El}\ \isavar{{\isasymGamma}}\ \isavar{a}\ \isavar{A}{\isasymrbrakk}\ {\isasymLongrightarrow}\ \isaconst{gml{\isacharunderscore}{\kern0pt}El}\ \isavar{{\isasymGamma}}\ {\isacharparenleft}{\kern0pt}\isaconst{gmlApp}\ \isavar{f}\ \isavar{a}{\isacharparenright}{\kern0pt}\ {\isacharparenleft}{\kern0pt}\isaconst{gml{\isacharunderscore}{\kern0pt}instT}\ \isavar{a}\ \isavar{B}{\isacharparenright}{\kern0pt}}%
}%
\SNIP{Hybrids-Paper-Statements:context:gset-0}{%
\isakeywordONE{context}\isamarkupfalse%
\ gset%
}%
\SNIP{Hybrids-Paper-Statements:thm:gs-allE-beta+1-0}{%
\isakeywordONE{thm}\isamarkupfalse%
\ gs{\isacharunderscore}{\kern0pt}allE{\isacharunderscore}{\kern0pt}beta%
\isanewline%
}%
\SNIP{Hybrids-Paper-Statements:thm:gs-allE-beta+1-1}{%
\isa{{\isasymlbrakk}\isavar{{\isasymGamma}}\ {\isasymturnstile}\ \isafree{sAll}\ {\isacharparenleft}{\kern0pt}\isactrlbold {\isasymlambda}\isavar{b}{\isacharparenright}{\kern0pt}{\isacharsemicolon}{\kern0pt}\ \isavar{{\isasymGamma}}\ {\isasymturnstile}\ \isafree{sS}\ \isavar{x}{\isasymrbrakk}\ {\isasymLongrightarrow}\ \isavar{{\isasymGamma}}\ {\isasymturnstile}\ \isaconst{bsub}\ \isavar{x}\ \isavar{b}}%
}%
\SNIP{Hybrids-Paper-Statements:thm:gs-allI-fr+1-0}{%
\isakeywordONE{thm}\isamarkupfalse%
\ gs{\isacharunderscore}{\kern0pt}allI{\isacharunderscore}{\kern0pt}fr%
\isanewline%
}%
\SNIP{Hybrids-Paper-Statements:thm:gs-allI-fr+1-1}{%
\isa{{\isasymlbrakk}\isaconst{wfc}\ \isavar{{\isasymGamma}}{\isacharsemicolon}{\kern0pt}\ {\isasymnot}\ \isaconst{free}\ \isavar{i}\ \isavar{{\isasymGamma}}{\isacharsemicolon}{\kern0pt}\ {\isasymnot}\ \isaconst{free}\ \isavar{i}\ {\isacharparenleft}{\kern0pt}\isactrlbold {\isasymlambda}\isavar{b}{\isacharparenright}{\kern0pt}{\isacharsemicolon}{\kern0pt}\ \isafree{sS}\ {\isacharparenleft}{\kern0pt}\isaconst{trmVar}\ \isavar{i}{\isacharparenright}{\kern0pt}\ {\isasymtriangleright}\ \isavar{{\isasymGamma}}\ {\isasymturnstile}\ \isaconst{bsub}\ {\isacharparenleft}{\kern0pt}\isaconst{trmVar}\ \isavar{i}{\isacharparenright}{\kern0pt}\ \isavar{b}{\isasymrbrakk}\ {\isasymLongrightarrow}\ \isavar{{\isasymGamma}}\ {\isasymturnstile}\ \isafree{sAll}\ {\isacharparenleft}{\kern0pt}\isactrlbold {\isasymlambda}\isavar{b}{\isacharparenright}{\kern0pt}}%
}%
\SNIP{Hybrids-Paper-Statements:thm:gs-allI-open+1-0}{%
\isakeywordONE{thm}\isamarkupfalse%
\ gs{\isacharunderscore}{\kern0pt}allI{\isacharunderscore}{\kern0pt}open%
\isanewline%
}%
\SNIP{Hybrids-Paper-Statements:thm:gs-allI-open+1-1}{%
\isa{\isafree{sS}\ \isactrlbold v\isactrlsub {\isadigit{0}}\ {\isasymtriangleright}\ {\isasymupharpoonleft}\isavar{{\isasymGamma}}\ {\isasymturnstile}\ \isavar{c}\ {\isasymLongrightarrow}\ \isavar{{\isasymGamma}}\ {\isasymturnstile}\ \isafree{sAll}\ {\isacharparenleft}{\kern0pt}\isactrlbold {\isasymlambda}\isavar{c}{\isacharparenright}{\kern0pt}}%
}%
\SNIP{Hybrids-Paper-Statements:thm:gs-andI+1-0}{%
\isakeywordONE{thm}\isamarkupfalse%
\ gs{\isacharunderscore}{\kern0pt}andI%
\isanewline%
}%
\SNIP{Hybrids-Paper-Statements:thm:gs-andI+1-1}{%
\isa{{\isasymlbrakk}\isavar{{\isasymGamma}}\ {\isasymturnstile}\ \isavar{a}{\isacharsemicolon}{\kern0pt}\ \isavar{{\isasymGamma}}\ {\isasymturnstile}\ \isavar{b}{\isasymrbrakk}\ {\isasymLongrightarrow}\ \isavar{{\isasymGamma}}\ {\isasymturnstile}\ \isavar{a}\ \isactrlbold {\isasymand}\ \isavar{b}}%
}%
\SNIP{Hybrids-Paper-Statements:thm:gs-and-TB+1-0}{%
\isakeywordONE{thm}\isamarkupfalse%
\ gs{\isacharunderscore}{\kern0pt}and{\isacharunderscore}{\kern0pt}TB%
\isanewline%
}%
\SNIP{Hybrids-Paper-Statements:thm:gs-and-TB+1-1}{%
\isa{{\isasymlbrakk}\isavar{{\isasymGamma}}\ {\isasymturnstile}\ \isavar{p}\ \isactrlbold B{\isacharsemicolon}{\kern0pt}\ \isavar{p}\ {\isasymtriangleright}\ \isavar{{\isasymGamma}}\ {\isasymturnstile}\ \isavar{q}\ \isactrlbold B{\isasymrbrakk}\ {\isasymLongrightarrow}\ \isavar{{\isasymGamma}}\ {\isasymturnstile}\ \isavar{p}\ \isactrlbold {\isasymand}\ \isavar{q}\ \isactrlbold B}%
}%
\SNIP{Hybrids-Paper-Statements:thm:gs-ballI+1-0}{%
\isakeywordONE{thm}\isamarkupfalse%
\ gs{\isacharunderscore}{\kern0pt}ballI%
\isanewline%
}%
\SNIP{Hybrids-Paper-Statements:thm:gs-ballI+1-1}{%
\isa{{\isasymlbrakk}\isaconst{wfc}\ \isavar{{\isasymGamma}}{\isacharsemicolon}{\kern0pt}\ \isavar{{\isasymGamma}}\ {\isasymturnstile}\ \isafree{sS}\ \isavar{a}{\isacharsemicolon}{\kern0pt}\ \isaconst{wft}\ \isavar{g}{\isacharsemicolon}{\kern0pt}\ {\isasymAnd}\isabound{{\isasymDelta}}\ \isabound{x}{\isachardot}{\kern0pt}\ {\isasymlbrakk}\isaconst{wfc}\ \isabound{{\isasymDelta}}{\isacharsemicolon}{\kern0pt}\ {\isasymAnd}\isabound{{\isasymphi}}{\isachardot}{\kern0pt}\ \isavar{{\isasymGamma}}\ {\isasymturnstile}\ \isabound{{\isasymphi}}\ {\isasymLongrightarrow}\ \isabound{{\isasymDelta}}\ {\isasymturnstile}\ \isabound{{\isasymphi}}{\isacharsemicolon}{\kern0pt}\ \isabound{{\isasymDelta}}\ {\isasymturnstile}\ \isafree{sS}\ \isabound{x}{\isacharsemicolon}{\kern0pt}\ \isabound{{\isasymDelta}}\ {\isasymturnstile}\ \isafree{sMem}\ \isabound{x}\ \isavar{a}{\isasymrbrakk}\ {\isasymLongrightarrow}\ \isabound{{\isasymDelta}}\ {\isasymturnstile}\ \isavar{g}\ \isactrlbold {\isasymcdot}\ \isabound{x}{\isasymrbrakk}\ {\isasymLongrightarrow}\ \isavar{{\isasymGamma}}\ {\isasymturnstile}\ \isaconst{sBall}\ \isavar{a}\ \isavar{g}}%
}%
\SNIP{Hybrids-Paper-Statements:thm:gs-contrapos+1-0}{%
\isakeywordONE{thm}\isamarkupfalse%
\ gs{\isacharunderscore}{\kern0pt}contrapos%
\isanewline%
}%
\SNIP{Hybrids-Paper-Statements:thm:gs-contrapos+1-1}{%
\isa{{\isasymlbrakk}\isavar{{\isasymGamma}}\ {\isasymturnstile}\ \isavar{p}\ \isactrlbold B{\isacharsemicolon}{\kern0pt}\ \isavar{p}\ {\isasymtriangleright}\ \isavar{{\isasymGamma}}\ {\isasymturnstile}\ \isavar{q}{\isacharsemicolon}{\kern0pt}\ \isavar{{\isasymGamma}}\ {\isasymturnstile}\ \isactrlbold {\isasymnot}\isavar{q}{\isasymrbrakk}\ {\isasymLongrightarrow}\ \isavar{{\isasymGamma}}\ {\isasymturnstile}\ \isactrlbold {\isasymnot}\isavar{p}}%
}%
\SNIP{Hybrids-Paper-Statements:thm:gs-conv-TB+1-0}{%
\isakeywordONE{thm}\isamarkupfalse%
\ gs{\isacharunderscore}{\kern0pt}conv{\isacharunderscore}{\kern0pt}TB%
\isanewline%
}%
\SNIP{Hybrids-Paper-Statements:thm:gs-conv-TB+1-1}{%
\isa{{\isasymlbrakk}\isavar{{\isasymGamma}}\ {\isasymturnstile}\ \isavar{q}\ \isactrlbold B{\isacharsemicolon}{\kern0pt}\ \isaconst{hstep}\ \isavar{p}\ \isavar{q}{\isacharsemicolon}{\kern0pt}\ \isaconst{wft}\ \isavar{p}{\isasymrbrakk}\ {\isasymLongrightarrow}\ \isavar{{\isasymGamma}}\ {\isasymturnstile}\ \isavar{p}\ \isactrlbold B}%
}%
\SNIP{Hybrids-Paper-Statements:thm:gs-eqD1+1-0}{%
\isakeywordONE{thm}\isamarkupfalse%
\ gs{\isacharunderscore}{\kern0pt}eqD{\isadigit{1}}%
\isanewline%
}%
\SNIP{Hybrids-Paper-Statements:thm:gs-eqD1+1-1}{%
\isa{\isavar{{\isasymGamma}}\ {\isasymturnstile}\ \isafree{sEq}\ \isavar{a}\ \isavar{b}\ {\isasymLongrightarrow}\ \isavar{{\isasymGamma}}\ {\isasymturnstile}\ \isafree{sS}\ \isavar{a}}%
}%
\SNIP{Hybrids-Paper-Statements:thm:gs-eqTI+1-0}{%
\isakeywordONE{thm}\isamarkupfalse%
\ gs{\isacharunderscore}{\kern0pt}eqTI%
\isanewline%
}%
\SNIP{Hybrids-Paper-Statements:thm:gs-eqTI+1-1}{%
\isa{{\isasymlbrakk}\isavar{{\isasymGamma}}\ {\isasymturnstile}\ \isafree{sS}\ \isavar{a}{\isacharsemicolon}{\kern0pt}\ \isavar{{\isasymGamma}}\ {\isasymturnstile}\ \isafree{sS}\ \isavar{b}{\isasymrbrakk}\ {\isasymLongrightarrow}\ \isavar{{\isasymGamma}}\ {\isasymturnstile}\ \isafree{sEq}\ \isavar{a}\ \isavar{b}\ \isactrlbold B}%
}%
\SNIP{Hybrids-Paper-Statements:thm:gs-eq-refl+1-0}{%
\isakeywordONE{thm}\isamarkupfalse%
\ gs{\isacharunderscore}{\kern0pt}eq{\isacharunderscore}{\kern0pt}refl%
\isanewline%
}%
\SNIP{Hybrids-Paper-Statements:thm:gs-eq-refl+1-1}{%
\isa{\isavar{{\isasymGamma}}\ {\isasymturnstile}\ \isafree{sS}\ \isavar{a}\ {\isasymLongrightarrow}\ \isavar{{\isasymGamma}}\ {\isasymturnstile}\ \isafree{sEq}\ \isavar{a}\ \isavar{a}}%
}%
\SNIP{Hybrids-Paper-Statements:thm:gs-eq-subs+1-0}{%
\isakeywordONE{thm}\isamarkupfalse%
\ gs{\isacharunderscore}{\kern0pt}eq{\isacharunderscore}{\kern0pt}subs%
\isanewline%
}%
\SNIP{Hybrids-Paper-Statements:thm:gs-eq-subs+1-1}{%
\isa{{\isasymlbrakk}\isavar{{\isasymGamma}}\ {\isasymturnstile}\ \isafree{sEq}\ \isavar{a}\ \isavar{b}{\isacharsemicolon}{\kern0pt}\ \isavar{{\isasymGamma}}\ {\isasymturnstile}\ {\isacharbrackleft}{\kern0pt}\isavar{i}{\isasymZpinj}\isavar{a}{\isacharbrackright}{\kern0pt}\isavar{p}{\isacharsemicolon}{\kern0pt}\ \isaconst{wft}\ \isavar{p}{\isasymrbrakk}\ {\isasymLongrightarrow}\ \isavar{{\isasymGamma}}\ {\isasymturnstile}\ {\isacharbrackleft}{\kern0pt}\isavar{i}{\isasymZpinj}\isavar{b}{\isacharbrackright}{\kern0pt}\isavar{p}}%
}%
\SNIP{Hybrids-Paper-Statements:thm:gs-eq-sym+1-0}{%
\isakeywordONE{thm}\isamarkupfalse%
\ gs{\isacharunderscore}{\kern0pt}eq{\isacharunderscore}{\kern0pt}sym%
\isanewline%
}%
\SNIP{Hybrids-Paper-Statements:thm:gs-eq-sym+1-1}{%
\isa{\isavar{{\isasymGamma}}\ {\isasymturnstile}\ \isafree{sEq}\ \isavar{a}\ \isavar{b}\ {\isasymLongrightarrow}\ \isavar{{\isasymGamma}}\ {\isasymturnstile}\ \isafree{sEq}\ \isavar{b}\ \isavar{a}}%
}%
\SNIP{Hybrids-Paper-Statements:thm:gs-eq-trans+1-0}{%
\isakeywordONE{thm}\isamarkupfalse%
\ gs{\isacharunderscore}{\kern0pt}eq{\isacharunderscore}{\kern0pt}trans%
\isanewline%
}%
\SNIP{Hybrids-Paper-Statements:thm:gs-eq-trans+1-1}{%
\isa{{\isasymlbrakk}\isavar{{\isasymGamma}}\ {\isasymturnstile}\ \isafree{sEq}\ \isavar{a}\ \isavar{b}{\isacharsemicolon}{\kern0pt}\ \isavar{{\isasymGamma}}\ {\isasymturnstile}\ \isafree{sEq}\ \isavar{b}\ \isavar{c}{\isasymrbrakk}\ {\isasymLongrightarrow}\ \isavar{{\isasymGamma}}\ {\isasymturnstile}\ \isafree{sEq}\ \isavar{a}\ \isavar{c}}%
}%
\SNIP{Hybrids-Paper-Statements:thm:gs-iffI+1-0}{%
\isakeywordONE{thm}\isamarkupfalse%
\ gs{\isacharunderscore}{\kern0pt}iffI%
\isanewline%
}%
\SNIP{Hybrids-Paper-Statements:thm:gs-iffI+1-1}{%
\isa{{\isasymlbrakk}\isavar{{\isasymGamma}}\ {\isasymturnstile}\ \isavar{p}\ \isactrlbold B{\isacharsemicolon}{\kern0pt}\ \isavar{{\isasymGamma}}\ {\isasymturnstile}\ \isavar{q}\ \isactrlbold B{\isacharsemicolon}{\kern0pt}\ \isavar{p}\ {\isasymtriangleright}\ \isavar{{\isasymGamma}}\ {\isasymturnstile}\ \isavar{q}{\isacharsemicolon}{\kern0pt}\ \isavar{q}\ {\isasymtriangleright}\ \isavar{{\isasymGamma}}\ {\isasymturnstile}\ \isavar{p}{\isasymrbrakk}\ {\isasymLongrightarrow}\ \isavar{{\isasymGamma}}\ {\isasymturnstile}\ \isavar{p}\ \isactrlbold {\isasymlongleftrightarrow}\ \isavar{q}}%
}%
\SNIP{Hybrids-Paper-Statements:thm:gs-memS+1-0}{%
\isakeywordONE{thm}\isamarkupfalse%
\ gs{\isacharunderscore}{\kern0pt}memS%
\isanewline%
}%
\SNIP{Hybrids-Paper-Statements:thm:gs-memS+1-1}{%
\isa{{\isasymlbrakk}\isavar{{\isasymGamma}}\ {\isasymturnstile}\ \isafree{sMem}\ \isavar{x}\ \isavar{a}{\isacharsemicolon}{\kern0pt}\ \isavar{{\isasymGamma}}\ {\isasymturnstile}\ \isafree{sS}\ \isavar{a}{\isasymrbrakk}\ {\isasymLongrightarrow}\ \isavar{{\isasymGamma}}\ {\isasymturnstile}\ \isafree{sS}\ \isavar{x}}%
}%
\SNIP{Hybrids-Paper-Statements:thm:gs-memTI+1-0}{%
\isakeywordONE{thm}\isamarkupfalse%
\ gs{\isacharunderscore}{\kern0pt}memTI%
\isanewline%
}%
\SNIP{Hybrids-Paper-Statements:thm:gs-memTI+1-1}{%
\isa{{\isasymlbrakk}\isavar{{\isasymGamma}}\ {\isasymturnstile}\ \isafree{sS}\ \isavar{x}{\isacharsemicolon}{\kern0pt}\ \isavar{{\isasymGamma}}\ {\isasymturnstile}\ \isafree{sS}\ \isavar{a}{\isasymrbrakk}\ {\isasymLongrightarrow}\ \isavar{{\isasymGamma}}\ {\isasymturnstile}\ \isafree{sMem}\ \isavar{x}\ \isavar{a}\ \isactrlbold B}%
}%
\SNIP{Hybrids-Paper-Statements:thm:gs-mem-eqL+1-0}{%
\isakeywordONE{thm}\isamarkupfalse%
\ gs{\isacharunderscore}{\kern0pt}mem{\isacharunderscore}{\kern0pt}eqL%
\isanewline%
}%
\SNIP{Hybrids-Paper-Statements:thm:gs-mem-eqL+1-1}{%
\isa{{\isasymlbrakk}\isavar{{\isasymGamma}}\ {\isasymturnstile}\ \isafree{sEq}\ \isavar{x}\ \isavar{y}{\isacharsemicolon}{\kern0pt}\ \isavar{{\isasymGamma}}\ {\isasymturnstile}\ \isafree{sMem}\ \isavar{x}\ \isavar{a}{\isasymrbrakk}\ {\isasymLongrightarrow}\ \isavar{{\isasymGamma}}\ {\isasymturnstile}\ \isafree{sMem}\ \isavar{y}\ \isavar{a}}%
}%
\SNIP{Hybrids-Paper-Statements:thm:gs-mem-eqR+1-0}{%
\isakeywordONE{thm}\isamarkupfalse%
\ gs{\isacharunderscore}{\kern0pt}mem{\isacharunderscore}{\kern0pt}eqR%
\isanewline%
}%
\SNIP{Hybrids-Paper-Statements:thm:gs-mem-eqR+1-1}{%
\isa{{\isasymlbrakk}\isavar{{\isasymGamma}}\ {\isasymturnstile}\ \isafree{sEq}\ \isavar{a}\ \isavar{b}{\isacharsemicolon}{\kern0pt}\ \isavar{{\isasymGamma}}\ {\isasymturnstile}\ \isafree{sMem}\ \isavar{x}\ \isavar{a}{\isasymrbrakk}\ {\isasymLongrightarrow}\ \isavar{{\isasymGamma}}\ {\isasymturnstile}\ \isafree{sMem}\ \isavar{x}\ \isavar{b}}%
}%
\SNIP{Hybrids-Paper-Statements:thm:gs-mem-hyp+1-0}{%
\isakeywordONE{thm}\isamarkupfalse%
\ gs{\isacharunderscore}{\kern0pt}mem{\isacharunderscore}{\kern0pt}hyp%
\isanewline%
}%
\SNIP{Hybrids-Paper-Statements:thm:gs-mem-hyp+1-1}{%
\isa{{\isasymlbrakk}\isavar{c}\ {\isacharbar}{\kern0pt}{\isasymin}{\isacharbar}{\kern0pt}\ \isavar{{\isasymGamma}}{\isacharsemicolon}{\kern0pt}\ \isaconst{wft}\ \isavar{c}{\isasymrbrakk}\ {\isasymLongrightarrow}\ \isavar{{\isasymGamma}}\ {\isasymturnstile}\ \isavar{c}}%
}%
\SNIP{Hybrids-Paper-Statements:thm:gs-not-allE+1-0}{%
\isakeywordONE{thm}\isamarkupfalse%
\ gs{\isacharunderscore}{\kern0pt}not{\isacharunderscore}{\kern0pt}allE%
\isanewline%
}%
\SNIP{Hybrids-Paper-Statements:thm:gs-not-allE+1-1}{%
\isa{{\isasymlbrakk}\isavar{{\isasymGamma}}\ {\isasymturnstile}\ \isactrlbold {\isasymnot}\isafree{sAll}\ \isavar{f}{\isacharsemicolon}{\kern0pt}\ \isafree{sS}\ \isactrlbold v\isactrlsub {\isadigit{0}}\ {\isasymtriangleright}\ \isactrlbold {\isasymnot}{\isacharparenleft}{\kern0pt}{\isasymupharpoonleft}\isavar{f}{\isacharparenright}{\kern0pt}\ \isactrlbold {\isasymcdot}\ \isactrlbold v\isactrlsub {\isadigit{0}}\ {\isasymtriangleright}\ {\isasymupharpoonleft}\isavar{{\isasymGamma}}\ {\isasymturnstile}\ {\isasymupharpoonleft}\isavar{c}{\isasymrbrakk}\ {\isasymLongrightarrow}\ \isavar{{\isasymGamma}}\ {\isasymturnstile}\ \isavar{c}}%
}%
\SNIP{Hybrids-Paper-Statements:thm:gs-subD+1-0}{%
\isakeywordONE{thm}\isamarkupfalse%
\ gs{\isacharunderscore}{\kern0pt}subD%
\isanewline%
}%
\SNIP{Hybrids-Paper-Statements:thm:gs-subD+1-1}{%
\isa{{\isasymlbrakk}\isavar{{\isasymGamma}}\ {\isasymturnstile}\ \isaconst{sSub}\ \isavar{a}\ \isavar{b}{\isacharsemicolon}{\kern0pt}\ \isavar{{\isasymGamma}}\ {\isasymturnstile}\ \isafree{sS}\ \isavar{x}{\isacharsemicolon}{\kern0pt}\ \isavar{{\isasymGamma}}\ {\isasymturnstile}\ \isafree{sMem}\ \isavar{x}\ \isavar{a}{\isasymrbrakk}\ {\isasymLongrightarrow}\ \isavar{{\isasymGamma}}\ {\isasymturnstile}\ \isafree{sMem}\ \isavar{x}\ \isavar{b}}%
}%
\SNIP{Hybrids-Paper-Statements:thm:gs-subI+1-0}{%
\isakeywordONE{thm}\isamarkupfalse%
\ gs{\isacharunderscore}{\kern0pt}subI%
\isanewline%
}%
\SNIP{Hybrids-Paper-Statements:thm:gs-subI+1-1}{%
\isa{{\isasymlbrakk}\isaconst{wfc}\ \isavar{{\isasymGamma}}{\isacharsemicolon}{\kern0pt}\ \isavar{{\isasymGamma}}\ {\isasymturnstile}\ \isafree{sS}\ \isavar{a}{\isacharsemicolon}{\kern0pt}\ \isaconst{wft}\ \isavar{b}{\isacharsemicolon}{\kern0pt}\ {\isasymAnd}\isabound{{\isasymDelta}}\ \isabound{x}{\isachardot}{\kern0pt}\ {\isasymlbrakk}\isaconst{wfc}\ \isabound{{\isasymDelta}}{\isacharsemicolon}{\kern0pt}\ {\isasymAnd}\isabound{{\isasymphi}}{\isachardot}{\kern0pt}\ \isavar{{\isasymGamma}}\ {\isasymturnstile}\ \isabound{{\isasymphi}}\ {\isasymLongrightarrow}\ \isabound{{\isasymDelta}}\ {\isasymturnstile}\ \isabound{{\isasymphi}}{\isacharsemicolon}{\kern0pt}\ \isabound{{\isasymDelta}}\ {\isasymturnstile}\ \isafree{sS}\ \isabound{x}{\isacharsemicolon}{\kern0pt}\ \isabound{{\isasymDelta}}\ {\isasymturnstile}\ \isafree{sMem}\ \isabound{x}\ \isavar{a}{\isasymrbrakk}\ {\isasymLongrightarrow}\ \isabound{{\isasymDelta}}\ {\isasymturnstile}\ \isafree{sMem}\ \isabound{x}\ \isavar{b}{\isasymrbrakk}\ {\isasymLongrightarrow}\ \isavar{{\isasymGamma}}\ {\isasymturnstile}\ \isaconst{sSub}\ \isavar{a}\ \isavar{b}}%
}%
\SNIP{Hybrids-Paper-Statements:thm:gs-wpI-all+1-0}{%
\isakeywordONE{thm}\isamarkupfalse%
\ gs{\isacharunderscore}{\kern0pt}wpI{\isacharunderscore}{\kern0pt}all%
\isanewline%
}%
\SNIP{Hybrids-Paper-Statements:thm:gs-wpI-all+1-1}{%
\isa{{\isasymlbrakk}\isaconst{wfc}\ \isavar{{\isasymGamma}}{\isacharsemicolon}{\kern0pt}\ {\isasymAnd}\isabound{{\isasymDelta}}\ \isabound{x}{\isachardot}{\kern0pt}\ {\isasymlbrakk}\isaconst{wfc}\ \isabound{{\isasymDelta}}{\isacharsemicolon}{\kern0pt}\ {\isasymAnd}\isabound{{\isasymphi}}{\isachardot}{\kern0pt}\ \isavar{{\isasymGamma}}\ {\isasymturnstile}\ \isabound{{\isasymphi}}\ {\isasymLongrightarrow}\ \isabound{{\isasymDelta}}\ {\isasymturnstile}\ \isabound{{\isasymphi}}{\isacharsemicolon}{\kern0pt}\ \isabound{{\isasymDelta}}\ {\isasymturnstile}\ \isafree{sS}\ \isabound{x}{\isasymrbrakk}\ {\isasymLongrightarrow}\ \isabound{{\isasymDelta}}\ {\isasymturnstile}\ \isaconst{bsub}\ \isabound{x}\ \isavar{b}{\isasymrbrakk}\ {\isasymLongrightarrow}\ \isavar{{\isasymGamma}}\ {\isasymturnstile}\ \isafree{sAll}\ {\isacharparenleft}{\kern0pt}\isactrlbold {\isasymlambda}\isavar{b}{\isacharparenright}{\kern0pt}}%
}%
\SNIP{Hybrids-Paper-Statements:thm:gz-allE-ms+1-0}{%
\isakeywordONE{thm}\isamarkupfalse%
\ gz{\isacharunderscore}{\kern0pt}allE{\isacharunderscore}{\kern0pt}ms%
\isanewline%
}%
\SNIP{Hybrids-Paper-Statements:thm:gz-allE-ms+1-1}{%
\isa{{\isasymlbrakk}\isavar{{\isasymDelta}}\ {\isasymturnstile}\ \isaconst{gzms}\ \isavar{ts}\ {\isasymdownharpoonleft}\ \isafree{sAll}\ {\isacharparenleft}{\kern0pt}\isactrlbold {\isasymlambda}\isavar{b}{\isacharparenright}{\kern0pt}{\isacharsemicolon}{\kern0pt}\ \isavar{{\isasymDelta}}\ {\isasymturnstile}\ \isafree{sS}\ \isavar{x}{\isasymrbrakk}\ {\isasymLongrightarrow}\ \isavar{{\isasymDelta}}\ {\isasymturnstile}\ \isaconst{gzms}\ {\isacharparenleft}{\kern0pt}\isavar{x}\ {\isacharhash}{\kern0pt}\ \isavar{ts}{\isacharparenright}{\kern0pt}\ {\isasymdownharpoonleft}\ \isavar{b}}%
}%
\SNIP{Hybrids-Paper-Statements:thm:gz-allI-ms+1-0}{%
\isakeywordONE{thm}\isamarkupfalse%
\ gz{\isacharunderscore}{\kern0pt}allI{\isacharunderscore}{\kern0pt}ms%
\isanewline%
}%
\SNIP{Hybrids-Paper-Statements:thm:gz-allI-ms+1-1}{%
\isa{{\isasymlbrakk}\isaconst{wfc}\ \isavar{{\isasymDelta}}{\isacharsemicolon}{\kern0pt}\ {\isasymAnd}\isabound{{\isasymDelta}{\isacharprime}{\kern0pt}}\ \isabound{x}{\isachardot}{\kern0pt}\ {\isasymlbrakk}\isaconst{wfc}\ \isabound{{\isasymDelta}{\isacharprime}{\kern0pt}}{\isacharsemicolon}{\kern0pt}\ {\isasymAnd}\isabound{{\isasymphi}}{\isachardot}{\kern0pt}\ \isavar{{\isasymDelta}}\ {\isasymturnstile}\ \isabound{{\isasymphi}}\ {\isasymLongrightarrow}\ \isabound{{\isasymDelta}{\isacharprime}{\kern0pt}}\ {\isasymturnstile}\ \isabound{{\isasymphi}}{\isacharsemicolon}{\kern0pt}\ \isabound{{\isasymDelta}{\isacharprime}{\kern0pt}}\ {\isasymturnstile}\ \isafree{sS}\ \isabound{x}{\isasymrbrakk}\ {\isasymLongrightarrow}\ \isabound{{\isasymDelta}{\isacharprime}{\kern0pt}}\ {\isasymturnstile}\ \isaconst{gzms}\ {\isacharparenleft}{\kern0pt}\isabound{x}\ {\isacharhash}{\kern0pt}\ \isavar{ts}{\isacharparenright}{\kern0pt}\ {\isasymdownharpoonleft}\ \isavar{b}{\isasymrbrakk}\ {\isasymLongrightarrow}\ \isavar{{\isasymDelta}}\ {\isasymturnstile}\ \isaconst{gzms}\ \isavar{ts}\ {\isasymdownharpoonleft}\ \isafree{sAll}\ {\isacharparenleft}{\kern0pt}\isactrlbold {\isasymlambda}\isavar{b}{\isacharparenright}{\kern0pt}}%
}%
\SNIP{Hybrids-Paper-Statements:thm:gz-bexE-fr+1-0}{%
\isakeywordONE{thm}\isamarkupfalse%
\ gz{\isacharunderscore}{\kern0pt}bexE{\isacharunderscore}{\kern0pt}fr%
\isanewline%
}%
\SNIP{Hybrids-Paper-Statements:thm:gz-bexE-fr+1-1}{%
\isa{{\isasymlbrakk}\isaconst{wfc}\ \isavar{{\isasymDelta}}{\isacharsemicolon}{\kern0pt}\ \isavar{{\isasymDelta}}\ {\isasymturnstile}\ \isaconst{sBex}\ \isavar{a}\ \isavar{g}{\isacharsemicolon}{\kern0pt}\ {\isasymAnd}\isabound{{\isasymDelta}{\isacharprime}{\kern0pt}}\ \isabound{x}{\isachardot}{\kern0pt}\ {\isasymlbrakk}\isaconst{wfc}\ \isabound{{\isasymDelta}{\isacharprime}{\kern0pt}}{\isacharsemicolon}{\kern0pt}\ {\isasymAnd}\isabound{{\isasymphi}}{\isachardot}{\kern0pt}\ \isavar{{\isasymDelta}}\ {\isasymturnstile}\ \isabound{{\isasymphi}}\ {\isasymLongrightarrow}\ \isabound{{\isasymDelta}{\isacharprime}{\kern0pt}}\ {\isasymturnstile}\ \isabound{{\isasymphi}}{\isacharsemicolon}{\kern0pt}\ \isabound{{\isasymDelta}{\isacharprime}{\kern0pt}}\ {\isasymturnstile}\ \isafree{sS}\ \isabound{x}{\isacharsemicolon}{\kern0pt}\ \isabound{{\isasymDelta}{\isacharprime}{\kern0pt}}\ {\isasymturnstile}\ \isafree{sMem}\ \isabound{x}\ \isavar{a}{\isacharsemicolon}{\kern0pt}\ \isabound{{\isasymDelta}{\isacharprime}{\kern0pt}}\ {\isasymturnstile}\ \isavar{g}\ \isactrlbold {\isasymcdot}\ \isabound{x}{\isasymrbrakk}\ {\isasymLongrightarrow}\ \isabound{{\isasymDelta}{\isacharprime}{\kern0pt}}\ {\isasymturnstile}\ \isavar{G}{\isasymrbrakk}\ {\isasymLongrightarrow}\ \isavar{{\isasymDelta}}\ {\isasymturnstile}\ \isavar{G}}%
}%
\SNIP{Hybrids-Paper-Statements:thm:gz-exE-ms+1-0}{%
\isakeywordONE{thm}\isamarkupfalse%
\ gz{\isacharunderscore}{\kern0pt}exE{\isacharunderscore}{\kern0pt}ms%
\isanewline%
}%
\SNIP{Hybrids-Paper-Statements:thm:gz-exE-ms+1-1}{%
\isa{{\isasymlbrakk}\isaconst{wfc}\ \isavar{{\isasymDelta}}{\isacharsemicolon}{\kern0pt}\ \isavar{{\isasymDelta}}\ {\isasymturnstile}\ \isaconst{gzms}\ \isavar{ts}\ {\isasymdownharpoonleft}\ {\isacharparenleft}{\kern0pt}\isactrlbold {\isasymnot}\isafree{sAll}\ {\isacharparenleft}{\kern0pt}\isactrlbold {\isasymlambda}{\isacharparenleft}{\kern0pt}\isactrlbold {\isasymnot}\isavar{c}{\isacharparenright}{\kern0pt}{\isacharparenright}{\kern0pt}{\isacharparenright}{\kern0pt}{\isacharsemicolon}{\kern0pt}\ {\isasymAnd}\isabound{{\isasymDelta}{\isacharprime}{\kern0pt}}\ \isabound{x}{\isachardot}{\kern0pt}\ {\isasymlbrakk}\isaconst{wfc}\ \isabound{{\isasymDelta}{\isacharprime}{\kern0pt}}{\isacharsemicolon}{\kern0pt}\ {\isasymAnd}\isabound{{\isasymphi}}{\isachardot}{\kern0pt}\ \isavar{{\isasymDelta}}\ {\isasymturnstile}\ \isabound{{\isasymphi}}\ {\isasymLongrightarrow}\ \isabound{{\isasymDelta}{\isacharprime}{\kern0pt}}\ {\isasymturnstile}\ \isabound{{\isasymphi}}{\isacharsemicolon}{\kern0pt}\ \isabound{{\isasymDelta}{\isacharprime}{\kern0pt}}\ {\isasymturnstile}\ \isafree{sS}\ \isabound{x}{\isacharsemicolon}{\kern0pt}\ \isabound{{\isasymDelta}{\isacharprime}{\kern0pt}}\ {\isasymturnstile}\ \isaconst{gzms}\ {\isacharparenleft}{\kern0pt}\isabound{x}\ {\isacharhash}{\kern0pt}\ \isavar{ts}{\isacharparenright}{\kern0pt}\ {\isasymdownharpoonleft}\ \isavar{c}{\isasymrbrakk}\ {\isasymLongrightarrow}\ \isabound{{\isasymDelta}{\isacharprime}{\kern0pt}}\ {\isasymturnstile}\ \isavar{G}{\isasymrbrakk}\ {\isasymLongrightarrow}\ \isavar{{\isasymDelta}}\ {\isasymturnstile}\ \isavar{G}}%
}%
\SNIP{Hybrids-Paper-Statements:thm:gz-exI-ms+1-0}{%
\isakeywordONE{thm}\isamarkupfalse%
\ gz{\isacharunderscore}{\kern0pt}exI{\isacharunderscore}{\kern0pt}ms%
\isanewline%
}%
\SNIP{Hybrids-Paper-Statements:thm:gz-exI-ms+1-1}{%
\isa{{\isasymlbrakk}\isavar{{\isasymDelta}}\ {\isasymturnstile}\ \isaconst{gzms}\ {\isacharparenleft}{\kern0pt}\isavar{x}\ {\isacharhash}{\kern0pt}\ \isavar{ts}{\isacharparenright}{\kern0pt}\ {\isasymdownharpoonleft}\ \isavar{c}{\isacharsemicolon}{\kern0pt}\ \isavar{{\isasymDelta}}\ {\isasymturnstile}\ \isafree{sS}\ \isavar{x}{\isasymrbrakk}\ {\isasymLongrightarrow}\ \isavar{{\isasymDelta}}\ {\isasymturnstile}\ \isaconst{gzms}\ \isavar{ts}\ {\isasymdownharpoonleft}\ {\isacharparenleft}{\kern0pt}\isactrlbold {\isasymnot}\isafree{sAll}\ {\isacharparenleft}{\kern0pt}\isactrlbold {\isasymlambda}{\isacharparenleft}{\kern0pt}\isactrlbold {\isasymnot}\isavar{c}{\isacharparenright}{\kern0pt}{\isacharparenright}{\kern0pt}{\isacharparenright}{\kern0pt}}%
}%
\SNIP{Hybrids-Paper-Statements:thm:gz-ex-shape-I+1-0}{%
\isakeywordONE{thm}\isamarkupfalse%
\ gz{\isacharunderscore}{\kern0pt}ex{\isacharunderscore}{\kern0pt}shape{\isacharunderscore}{\kern0pt}I%
\isanewline%
}%
\SNIP{Hybrids-Paper-Statements:thm:gz-ex-shape-I+1-1}{%
\isa{{\isasymlbrakk}\isavar{{\isasymDelta}}\ {\isasymturnstile}\ \isaconst{bsub}\ \isavar{a}\ \isavar{c}{\isacharsemicolon}{\kern0pt}\ \isavar{{\isasymDelta}}\ {\isasymturnstile}\ \isafree{sS}\ \isavar{a}{\isasymrbrakk}\ {\isasymLongrightarrow}\ \isavar{{\isasymDelta}}\ {\isasymturnstile}\ \isactrlbold {\isasymnot}\isafree{sAll}\ {\isacharparenleft}{\kern0pt}\isactrlbold {\isasymlambda}{\isacharparenleft}{\kern0pt}\isactrlbold {\isasymnot}\isavar{c}{\isacharparenright}{\kern0pt}{\isacharparenright}{\kern0pt}}%
}%
\SNIP{Hybrids-Paper-Statements:thm:gz-ex-shape-sEx+1-0}{%
\isakeywordONE{thm}\isamarkupfalse%
\ gz{\isacharunderscore}{\kern0pt}ex{\isacharunderscore}{\kern0pt}shape{\isacharunderscore}{\kern0pt}sEx%
\isanewline%
}%
\SNIP{Hybrids-Paper-Statements:thm:gz-ex-shape-sEx+1-1}{%
\isa{\isavar{{\isasymDelta}}\ {\isasymturnstile}\ \isactrlbold {\isasymnot}\isafree{sAll}\ {\isacharparenleft}{\kern0pt}\isactrlbold {\isasymlambda}{\isacharparenleft}{\kern0pt}\isactrlbold {\isasymnot}\isavar{c}{\isacharparenright}{\kern0pt}{\isacharparenright}{\kern0pt}\ {\isasymLongrightarrow}\ \isavar{{\isasymDelta}}\ {\isasymturnstile}\ \isaconst{sEx}\ {\isacharparenleft}{\kern0pt}\isactrlbold {\isasymlambda}\isavar{c}{\isacharparenright}{\kern0pt}}%
}%
\SNIP{Hybrids-Paper-Statements:thm:gz-negI-shape+1-0}{%
\isakeywordONE{thm}\isamarkupfalse%
\ gz{\isacharunderscore}{\kern0pt}negI{\isacharunderscore}{\kern0pt}shape%
\isanewline%
}%
\SNIP{Hybrids-Paper-Statements:thm:gz-negI-shape+1-1}{%
\isa{{\isasymlbrakk}\isavar{{\isasymDelta}}\ {\isasymturnstile}\ \isavar{a}\ \isactrlbold B{\isacharsemicolon}{\kern0pt}\ \isavar{a}\ {\isasymtriangleright}\ \isavar{{\isasymDelta}}\ {\isasymturnstile}\ \isavar{b}{\isacharsemicolon}{\kern0pt}\ \isavar{a}\ {\isasymtriangleright}\ \isavar{{\isasymDelta}}\ {\isasymturnstile}\ \isactrlbold {\isasymnot}\isavar{b}{\isasymrbrakk}\ {\isasymLongrightarrow}\ \isavar{{\isasymDelta}}\ {\isasymturnstile}\ \isactrlbold {\isasymnot}\isavar{a}}%
}%
\SNIP{Hybrids-Paper-Statements:context:gsetW-bati-0}{%
\isakeywordONE{context}\isamarkupfalse%
\ gsetW{\isacharunderscore}{\kern0pt}bati%
}%
\SNIP{Hybrids-Paper-Statements:thm:gs-bati-0}{%
\isakeywordONE{thm}\isamarkupfalse%
\ gs{\isacharunderscore}{\kern0pt}bati%
\isanewline%
}%
\SNIP{Hybrids-Paper-Statements:thm:gs-bati-1}{%
\isa{{\isasymlbrakk}\isavar{{\isasymGamma}}\ {\isasymturnstile}\ \isafree{sS}\ \isavar{a}{\isacharsemicolon}{\kern0pt}\ \isavar{{\isasymGamma}}\ {\isasymturnstile}\ \isaconst{sBall}\ \isavar{a}\ {\isacharparenleft}{\kern0pt}\isactrlbold {\isasymlambda}{\isacharparenleft}{\kern0pt}{\isacharparenleft}{\kern0pt}{\isasymupharpoonleft}\isavar{f}{\isacharparenright}{\kern0pt}\ \isactrlbold {\isasymcdot}\ \isactrlbold v\isactrlsub {\isadigit{0}}\ \isactrlbold B{\isacharparenright}{\kern0pt}{\isacharparenright}{\kern0pt}{\isasymrbrakk}\ {\isasymLongrightarrow}\ \isavar{{\isasymGamma}}\ {\isasymturnstile}\ \isaconst{sBall}\ \isavar{a}\ \isavar{f}\ \isactrlbold B}%
}%
\SNIP{Hybrids-Paper-Statements:context:gset-bati-0}{%
\isakeywordONE{context}\isamarkupfalse%
\ gset{\isacharunderscore}{\kern0pt}bati%
}%
\SNIP{Hybrids-Paper-Statements:thm:gs-bati+1-0}{%
\isakeywordONE{thm}\isamarkupfalse%
\ gs{\isacharunderscore}{\kern0pt}bati%
\isanewline%
}%
\SNIP{Hybrids-Paper-Statements:thm:gs-bati+1-1}{%
\isa{{\isasymlbrakk}\isavar{{\isasymGamma}}\ {\isasymturnstile}\ \isafree{sS}\ \isavar{a}{\isacharsemicolon}{\kern0pt}\ \isavar{{\isasymGamma}}\ {\isasymturnstile}\ \isaconst{sBall}\ \isavar{a}\ {\isacharparenleft}{\kern0pt}\isactrlbold {\isasymlambda}{\isacharparenleft}{\kern0pt}{\isacharparenleft}{\kern0pt}{\isasymupharpoonleft}\isavar{f}{\isacharparenright}{\kern0pt}\ \isactrlbold {\isasymcdot}\ \isactrlbold v\isactrlsub {\isadigit{0}}\ \isactrlbold B{\isacharparenright}{\kern0pt}{\isacharparenright}{\kern0pt}{\isasymrbrakk}\ {\isasymLongrightarrow}\ \isavar{{\isasymGamma}}\ {\isasymturnstile}\ \isaconst{sBall}\ \isavar{a}\ \isavar{f}\ \isactrlbold B}%
}%
\SNIP{Hybrids-Paper-Statements:context:gsetW-choice-0}{%
\isakeywordONE{context}\isamarkupfalse%
\ gsetW{\isacharunderscore}{\kern0pt}choice%
}%
\SNIP{Hybrids-Paper-Statements:thm:gs-ch-S-0}{%
\isakeywordONE{thm}\isamarkupfalse%
\ gs{\isacharunderscore}{\kern0pt}ch{\isacharunderscore}{\kern0pt}S%
\isanewline%
}%
\SNIP{Hybrids-Paper-Statements:thm:gs-ch-S-1}{%
\isa{{\isasymlbrakk}\isavar{{\isasymGamma}}\ {\isasymturnstile}\ \isafree{sAll}\ {\isacharparenleft}{\kern0pt}\isactrlbold {\isasymlambda}{\isacharparenleft}{\kern0pt}{\isacharparenleft}{\kern0pt}{\isasymupharpoonleft}\isavar{f}{\isacharparenright}{\kern0pt}\ \isactrlbold {\isasymcdot}\ \isactrlbold v\isactrlsub {\isadigit{0}}\ \isactrlbold B{\isacharparenright}{\kern0pt}{\isacharparenright}{\kern0pt}{\isacharsemicolon}{\kern0pt}\ \isavar{{\isasymGamma}}\ {\isasymturnstile}\ \isaconst{sEx}\ \isavar{f}{\isasymrbrakk}\ {\isasymLongrightarrow}\ \isavar{{\isasymGamma}}\ {\isasymturnstile}\ \isafree{sS}\ {\isacharparenleft}{\kern0pt}\isafree{sCh}\ \isavar{f}{\isacharparenright}{\kern0pt}}%
}%
\SNIP{Hybrids-Paper-Statements:thm:gs-ch-spec-0}{%
\isakeywordONE{thm}\isamarkupfalse%
\ gs{\isacharunderscore}{\kern0pt}ch{\isacharunderscore}{\kern0pt}spec%
\isanewline%
}%
\SNIP{Hybrids-Paper-Statements:thm:gs-ch-spec-1}{%
\isa{{\isasymlbrakk}\isavar{{\isasymGamma}}\ {\isasymturnstile}\ \isafree{sAll}\ {\isacharparenleft}{\kern0pt}\isactrlbold {\isasymlambda}{\isacharparenleft}{\kern0pt}{\isacharparenleft}{\kern0pt}{\isasymupharpoonleft}\isavar{f}{\isacharparenright}{\kern0pt}\ \isactrlbold {\isasymcdot}\ \isactrlbold v\isactrlsub {\isadigit{0}}\ \isactrlbold B{\isacharparenright}{\kern0pt}{\isacharparenright}{\kern0pt}{\isacharsemicolon}{\kern0pt}\ \isavar{{\isasymGamma}}\ {\isasymturnstile}\ \isaconst{sEx}\ \isavar{f}{\isasymrbrakk}\ {\isasymLongrightarrow}\ \isavar{{\isasymGamma}}\ {\isasymturnstile}\ \isavar{f}\ \isactrlbold {\isasymcdot}\ \isafree{sCh}\ \isavar{f}}%
}%
\SNIP{Hybrids-Paper-Statements:context:gset-choice-0}{%
\isakeywordONE{context}\isamarkupfalse%
\ gset{\isacharunderscore}{\kern0pt}choice%
}%
\SNIP{Hybrids-Paper-Statements:thm:gs-ch-S+1-0}{%
\isakeywordONE{thm}\isamarkupfalse%
\ gs{\isacharunderscore}{\kern0pt}ch{\isacharunderscore}{\kern0pt}S%
\isanewline%
}%
\SNIP{Hybrids-Paper-Statements:thm:gs-ch-S+1-1}{%
\isa{{\isasymlbrakk}\isavar{{\isasymGamma}}\ {\isasymturnstile}\ \isafree{sAll}\ {\isacharparenleft}{\kern0pt}\isactrlbold {\isasymlambda}{\isacharparenleft}{\kern0pt}{\isacharparenleft}{\kern0pt}{\isasymupharpoonleft}\isavar{f}{\isacharparenright}{\kern0pt}\ \isactrlbold {\isasymcdot}\ \isactrlbold v\isactrlsub {\isadigit{0}}\ \isactrlbold B{\isacharparenright}{\kern0pt}{\isacharparenright}{\kern0pt}{\isacharsemicolon}{\kern0pt}\ \isavar{{\isasymGamma}}\ {\isasymturnstile}\ \isaconst{sEx}\ \isavar{f}{\isasymrbrakk}\ {\isasymLongrightarrow}\ \isavar{{\isasymGamma}}\ {\isasymturnstile}\ \isafree{sS}\ {\isacharparenleft}{\kern0pt}\isafree{sCh}\ \isavar{f}{\isacharparenright}{\kern0pt}}%
}%
\SNIP{Hybrids-Paper-Statements:thm:gs-ch-spec+1-0}{%
\isakeywordONE{thm}\isamarkupfalse%
\ gs{\isacharunderscore}{\kern0pt}ch{\isacharunderscore}{\kern0pt}spec%
\isanewline%
}%
\SNIP{Hybrids-Paper-Statements:thm:gs-ch-spec+1-1}{%
\isa{{\isasymlbrakk}\isavar{{\isasymGamma}}\ {\isasymturnstile}\ \isafree{sAll}\ {\isacharparenleft}{\kern0pt}\isactrlbold {\isasymlambda}{\isacharparenleft}{\kern0pt}{\isacharparenleft}{\kern0pt}{\isasymupharpoonleft}\isavar{f}{\isacharparenright}{\kern0pt}\ \isactrlbold {\isasymcdot}\ \isactrlbold v\isactrlsub {\isadigit{0}}\ \isactrlbold B{\isacharparenright}{\kern0pt}{\isacharparenright}{\kern0pt}{\isacharsemicolon}{\kern0pt}\ \isavar{{\isasymGamma}}\ {\isasymturnstile}\ \isaconst{sEx}\ \isavar{f}{\isasymrbrakk}\ {\isasymLongrightarrow}\ \isavar{{\isasymGamma}}\ {\isasymturnstile}\ \isavar{f}\ \isactrlbold {\isasymcdot}\ \isafree{sCh}\ \isavar{f}}%
}%
\SNIP{Hybrids-Paper-Statements:context:gset-empty-0}{%
\isakeywordONE{context}\isamarkupfalse%
\ gset{\isacharunderscore}{\kern0pt}empty%
}%
\SNIP{Hybrids-Paper-Statements:thm:gs-emp-S+1-0}{%
\isakeywordONE{thm}\isamarkupfalse%
\ gs{\isacharunderscore}{\kern0pt}emp{\isacharunderscore}{\kern0pt}S%
\isanewline%
}%
\SNIP{Hybrids-Paper-Statements:thm:gs-emp-S+1-1}{%
\isa{\isavar{{\isasymGamma}}\ {\isasymturnstile}\ \isafree{sS}\ \isafree{sEmp}}%
}%
\SNIP{Hybrids-Paper-Statements:thm:gs-emp-nmem+1-0}{%
\isakeywordONE{thm}\isamarkupfalse%
\ gs{\isacharunderscore}{\kern0pt}emp{\isacharunderscore}{\kern0pt}nmem%
\isanewline%
}%
\SNIP{Hybrids-Paper-Statements:thm:gs-emp-nmem+1-1}{%
\isa{\isavar{{\isasymGamma}}\ {\isasymturnstile}\ \isafree{sS}\ \isavar{x}\ {\isasymLongrightarrow}\ \isavar{{\isasymGamma}}\ {\isasymturnstile}\ \isactrlbold {\isasymnot}\isafree{sMem}\ \isavar{x}\ \isafree{sEmp}}%
}%
\SNIP{Hybrids-Paper-Statements:thm:gz-strengthen+1-0}{%
\isakeywordONE{thm}\isamarkupfalse%
\ gz{\isacharunderscore}{\kern0pt}strengthen%
\isanewline%
}%
\SNIP{Hybrids-Paper-Statements:thm:gz-strengthen+1-1}{%
\isa{{\isasymlbrakk}\isafree{sS}\ {\isacharparenleft}{\kern0pt}\isaconst{trmVar}\ \isavar{j}{\isacharparenright}{\kern0pt}\ {\isasymtriangleright}\ \isavar{{\isasymDelta}}\ {\isasymturnstile}\ \isavar{c}{\isacharsemicolon}{\kern0pt}\ {\isasymnot}\ \isaconst{free}\ \isavar{j}\ \isavar{{\isasymDelta}}{\isacharsemicolon}{\kern0pt}\ {\isasymnot}\ \isaconst{free}\ \isavar{j}\ \isavar{c}{\isacharsemicolon}{\kern0pt}\ \isaconst{wfc}\ {\isacharparenleft}{\kern0pt}\isafree{sS}\ {\isacharparenleft}{\kern0pt}\isaconst{trmVar}\ \isavar{j}{\isacharparenright}{\kern0pt}\ {\isasymtriangleright}\ \isavar{{\isasymDelta}}{\isacharparenright}{\kern0pt}{\isasymrbrakk}\ {\isasymLongrightarrow}\ \isavar{{\isasymDelta}}\ {\isasymturnstile}\ \isavar{c}}%
}%
\SNIP{Hybrids-Paper-Statements:context:gsetW-conv-0}{%
\isakeywordONE{context}\isamarkupfalse%
\ gsetW{\isacharunderscore}{\kern0pt}conv%
}%
\SNIP{Hybrids-Paper-Statements:thm:gs-eq-conv-0}{%
\isakeywordONE{thm}\isamarkupfalse%
\ gs{\isacharunderscore}{\kern0pt}eq{\isacharunderscore}{\kern0pt}conv%
\isanewline%
}%
\SNIP{Hybrids-Paper-Statements:thm:gs-eq-conv-1}{%
\isa{{\isasymlbrakk}\isafree{HS}\ \isavar{t}\ \isavar{t{\isacharprime}{\kern0pt}}{\isacharsemicolon}{\kern0pt}\ \isavar{{\isasymGamma}}\ {\isasymturnstile}\ \isafree{sS}\ \isavar{t{\isacharprime}{\kern0pt}}{\isasymrbrakk}\ {\isasymLongrightarrow}\ \isavar{{\isasymGamma}}\ {\isasymturnstile}\ \isafree{sEq}\ \isavar{t}\ \isavar{t{\isacharprime}{\kern0pt}}}%
}%
\SNIP{Hybrids-Paper-Statements:context:gset-conv-0}{%
\isakeywordONE{context}\isamarkupfalse%
\ gset{\isacharunderscore}{\kern0pt}conv%
}%
\SNIP{Hybrids-Paper-Statements:thm:gs-eq-conv+1-0}{%
\isakeywordONE{thm}\isamarkupfalse%
\ gs{\isacharunderscore}{\kern0pt}eq{\isacharunderscore}{\kern0pt}conv%
\isanewline%
}%
\SNIP{Hybrids-Paper-Statements:thm:gs-eq-conv+1-1}{%
\isa{{\isasymlbrakk}\isaconst{hstep}\ \isavar{t}\ \isavar{t{\isacharprime}{\kern0pt}}{\isacharsemicolon}{\kern0pt}\ \isavar{{\isasymGamma}}\ {\isasymturnstile}\ \isafree{sS}\ \isavar{t{\isacharprime}{\kern0pt}}{\isasymrbrakk}\ {\isasymLongrightarrow}\ \isavar{{\isasymGamma}}\ {\isasymturnstile}\ \isafree{sEq}\ \isavar{t}\ \isavar{t{\isacharprime}{\kern0pt}}}%
}%
\SNIP{Hybrids-Paper-Statements:context:gsetW-ext-0}{%
\isakeywordONE{context}\isamarkupfalse%
\ gsetW{\isacharunderscore}{\kern0pt}ext%
}%
\SNIP{Hybrids-Paper-Statements:thm:gs-ext-0}{%
\isakeywordONE{thm}\isamarkupfalse%
\ gs{\isacharunderscore}{\kern0pt}ext%
\isanewline%
}%
\SNIP{Hybrids-Paper-Statements:thm:gs-ext-1}{%
\isa{{\isasymlbrakk}\isavar{{\isasymGamma}}\ {\isasymturnstile}\ \isafree{sS}\ \isavar{a}{\isacharsemicolon}{\kern0pt}\ \isavar{{\isasymGamma}}\ {\isasymturnstile}\ \isafree{sS}\ \isavar{b}{\isacharsemicolon}{\kern0pt}\ \isavar{{\isasymGamma}}\ {\isasymturnstile}\ \isafree{sAll}\ {\isacharparenleft}{\kern0pt}\isactrlbold {\isasymlambda}{\isacharparenleft}{\kern0pt}\isafree{sMem}\ \isactrlbold v\isactrlsub {\isadigit{0}}\ {\isacharparenleft}{\kern0pt}{\isasymupharpoonleft}\isavar{a}{\isacharparenright}{\kern0pt}\ \isactrlbold {\isasymlongleftrightarrow}\ \isafree{sMem}\ \isactrlbold v\isactrlsub {\isadigit{0}}\ {\isacharparenleft}{\kern0pt}{\isasymupharpoonleft}\isavar{b}{\isacharparenright}{\kern0pt}{\isacharparenright}{\kern0pt}{\isacharparenright}{\kern0pt}{\isasymrbrakk}\ {\isasymLongrightarrow}\ \isavar{{\isasymGamma}}\ {\isasymturnstile}\ \isafree{sEq}\ \isavar{a}\ \isavar{b}}%
}%
\SNIP{Hybrids-Paper-Statements:context:gset-ext-0}{%
\isakeywordONE{context}\isamarkupfalse%
\ gset{\isacharunderscore}{\kern0pt}ext%
}%
\SNIP{Hybrids-Paper-Statements:thm:gs-ext+1-0}{%
\isakeywordONE{thm}\isamarkupfalse%
\ gs{\isacharunderscore}{\kern0pt}ext%
\isanewline%
}%
\SNIP{Hybrids-Paper-Statements:thm:gs-ext+1-1}{%
\isa{{\isasymlbrakk}\isavar{{\isasymGamma}}\ {\isasymturnstile}\ \isafree{sS}\ \isavar{a}{\isacharsemicolon}{\kern0pt}\ \isavar{{\isasymGamma}}\ {\isasymturnstile}\ \isafree{sS}\ \isavar{b}{\isacharsemicolon}{\kern0pt}\ \isavar{{\isasymGamma}}\ {\isasymturnstile}\ \isafree{sAll}\ {\isacharparenleft}{\kern0pt}\isactrlbold {\isasymlambda}{\isacharparenleft}{\kern0pt}\isafree{sMem}\ \isactrlbold v\isactrlsub {\isadigit{0}}\ {\isacharparenleft}{\kern0pt}{\isasymupharpoonleft}\isavar{a}{\isacharparenright}{\kern0pt}\ \isactrlbold {\isasymlongleftrightarrow}\ \isafree{sMem}\ \isactrlbold v\isactrlsub {\isadigit{0}}\ {\isacharparenleft}{\kern0pt}{\isasymupharpoonleft}\isavar{b}{\isacharparenright}{\kern0pt}{\isacharparenright}{\kern0pt}{\isacharparenright}{\kern0pt}{\isasymrbrakk}\ {\isasymLongrightarrow}\ \isavar{{\isasymGamma}}\ {\isasymturnstile}\ \isafree{sEq}\ \isavar{a}\ \isavar{b}}%
}%
\SNIP{Hybrids-Paper-Statements:context:gsetW-pow-0}{%
\isakeywordONE{context}\isamarkupfalse%
\ gsetW{\isacharunderscore}{\kern0pt}pow%
}%
\SNIP{Hybrids-Paper-Statements:thm:gs-pow-S-0}{%
\isakeywordONE{thm}\isamarkupfalse%
\ gs{\isacharunderscore}{\kern0pt}pow{\isacharunderscore}{\kern0pt}S%
\isanewline%
}%
\SNIP{Hybrids-Paper-Statements:thm:gs-pow-S-1}{%
\isa{\isavar{{\isasymGamma}}\ {\isasymturnstile}\ \isafree{sS}\ \isavar{a}\ {\isasymLongrightarrow}\ \isavar{{\isasymGamma}}\ {\isasymturnstile}\ \isafree{sS}\ {\isacharparenleft}{\kern0pt}\isafree{sPow}\ \isavar{a}{\isacharparenright}{\kern0pt}}%
}%
\SNIP{Hybrids-Paper-Statements:thm:gs-pow-memI-0}{%
\isakeywordONE{thm}\isamarkupfalse%
\ gs{\isacharunderscore}{\kern0pt}pow{\isacharunderscore}{\kern0pt}memI%
\isanewline%
}%
\SNIP{Hybrids-Paper-Statements:thm:gs-pow-memI-1}{%
\isa{{\isasymlbrakk}\isavar{{\isasymGamma}}\ {\isasymturnstile}\ \isafree{sS}\ \isavar{x}{\isacharsemicolon}{\kern0pt}\ \isavar{{\isasymGamma}}\ {\isasymturnstile}\ \isaconst{sSub}\ \isavar{x}\ \isavar{a}{\isacharsemicolon}{\kern0pt}\ \isavar{{\isasymGamma}}\ {\isasymturnstile}\ \isafree{sS}\ \isavar{a}{\isasymrbrakk}\ {\isasymLongrightarrow}\ \isavar{{\isasymGamma}}\ {\isasymturnstile}\ \isafree{sMem}\ \isavar{x}\ {\isacharparenleft}{\kern0pt}\isafree{sPow}\ \isavar{a}{\isacharparenright}{\kern0pt}}%
}%
\SNIP{Hybrids-Paper-Statements:context:gset-pow-0}{%
\isakeywordONE{context}\isamarkupfalse%
\ gset{\isacharunderscore}{\kern0pt}pow%
}%
\SNIP{Hybrids-Paper-Statements:thm:gs-pow-S+1-0}{%
\isakeywordONE{thm}\isamarkupfalse%
\ gs{\isacharunderscore}{\kern0pt}pow{\isacharunderscore}{\kern0pt}S%
\isanewline%
}%
\SNIP{Hybrids-Paper-Statements:thm:gs-pow-S+1-1}{%
\isa{\isavar{{\isasymGamma}}\ {\isasymturnstile}\ \isafree{sS}\ \isavar{a}\ {\isasymLongrightarrow}\ \isavar{{\isasymGamma}}\ {\isasymturnstile}\ \isafree{sS}\ {\isacharparenleft}{\kern0pt}\isafree{sPow}\ \isavar{a}{\isacharparenright}{\kern0pt}}%
}%
\SNIP{Hybrids-Paper-Statements:thm:gs-pow-memI+1-0}{%
\isakeywordONE{thm}\isamarkupfalse%
\ gs{\isacharunderscore}{\kern0pt}pow{\isacharunderscore}{\kern0pt}memI%
\isanewline%
}%
\SNIP{Hybrids-Paper-Statements:thm:gs-pow-memI+1-1}{%
\isa{{\isasymlbrakk}\isavar{{\isasymGamma}}\ {\isasymturnstile}\ \isafree{sS}\ \isavar{x}{\isacharsemicolon}{\kern0pt}\ \isavar{{\isasymGamma}}\ {\isasymturnstile}\ \isaconst{sSub}\ \isavar{x}\ \isavar{a}{\isacharsemicolon}{\kern0pt}\ \isavar{{\isasymGamma}}\ {\isasymturnstile}\ \isafree{sS}\ \isavar{a}{\isasymrbrakk}\ {\isasymLongrightarrow}\ \isavar{{\isasymGamma}}\ {\isasymturnstile}\ \isafree{sMem}\ \isavar{x}\ {\isacharparenleft}{\kern0pt}\isafree{sPow}\ \isavar{a}{\isacharparenright}{\kern0pt}}%
}%
\SNIP{Hybrids-Paper-Statements:context:gsetW-rep-0}{%
\isakeywordONE{context}\isamarkupfalse%
\ gsetW{\isacharunderscore}{\kern0pt}rep%
}%
\SNIP{Hybrids-Paper-Statements:thm:gs-rep-S-0}{%
\isakeywordONE{thm}\isamarkupfalse%
\ gs{\isacharunderscore}{\kern0pt}rep{\isacharunderscore}{\kern0pt}S%
\isanewline%
}%
\SNIP{Hybrids-Paper-Statements:thm:gs-rep-S-1}{%
\isa{{\isasymlbrakk}\isavar{{\isasymGamma}}\ {\isasymturnstile}\ \isafree{sS}\ \isavar{a}{\isacharsemicolon}{\kern0pt}\ \isavar{{\isasymGamma}}\ {\isasymturnstile}\ \isaconst{sBall}\ \isavar{a}\ {\isacharparenleft}{\kern0pt}\isactrlbold {\isasymlambda}\isafree{sS}\ {\isacharparenleft}{\kern0pt}{\isacharparenleft}{\kern0pt}{\isasymupharpoonleft}\isavar{f}{\isacharparenright}{\kern0pt}\ \isactrlbold {\isasymcdot}\ \isactrlbold v\isactrlsub {\isadigit{0}}{\isacharparenright}{\kern0pt}{\isacharparenright}{\kern0pt}{\isasymrbrakk}\ {\isasymLongrightarrow}\ \isavar{{\isasymGamma}}\ {\isasymturnstile}\ \isafree{sS}\ {\isacharparenleft}{\kern0pt}\isafree{sRep}\ \isavar{a}\ \isavar{f}{\isacharparenright}{\kern0pt}}%
}%
\SNIP{Hybrids-Paper-Statements:thm:gs-rep-memD-0}{%
\isakeywordONE{thm}\isamarkupfalse%
\ gs{\isacharunderscore}{\kern0pt}rep{\isacharunderscore}{\kern0pt}memD%
\isanewline%
}%
\SNIP{Hybrids-Paper-Statements:thm:gs-rep-memD-1}{%
\isa{{\isasymlbrakk}\isavar{{\isasymGamma}}\ {\isasymturnstile}\ \isafree{sS}\ \isavar{a}{\isacharsemicolon}{\kern0pt}\ \isavar{{\isasymGamma}}\ {\isasymturnstile}\ \isaconst{sBall}\ \isavar{a}\ {\isacharparenleft}{\kern0pt}\isactrlbold {\isasymlambda}\isafree{sS}\ {\isacharparenleft}{\kern0pt}{\isacharparenleft}{\kern0pt}{\isasymupharpoonleft}\isavar{f}{\isacharparenright}{\kern0pt}\ \isactrlbold {\isasymcdot}\ \isactrlbold v\isactrlsub {\isadigit{0}}{\isacharparenright}{\kern0pt}{\isacharparenright}{\kern0pt}{\isacharsemicolon}{\kern0pt}\ \isavar{{\isasymGamma}}\ {\isasymturnstile}\ \isafree{sMem}\ \isavar{y}\ {\isacharparenleft}{\kern0pt}\isafree{sRep}\ \isavar{a}\ \isavar{f}{\isacharparenright}{\kern0pt}{\isasymrbrakk}\ {\isasymLongrightarrow}\ \isavar{{\isasymGamma}}\ {\isasymturnstile}\ \isaconst{sBex}\ \isavar{a}\ {\isacharparenleft}{\kern0pt}\isactrlbold {\isasymlambda}\isafree{sEq}\ {\isacharparenleft}{\kern0pt}{\isasymupharpoonleft}\isavar{y}{\isacharparenright}{\kern0pt}\ {\isacharparenleft}{\kern0pt}{\isacharparenleft}{\kern0pt}{\isasymupharpoonleft}\isavar{f}{\isacharparenright}{\kern0pt}\ \isactrlbold {\isasymcdot}\ \isactrlbold v\isactrlsub {\isadigit{0}}{\isacharparenright}{\kern0pt}{\isacharparenright}{\kern0pt}}%
}%
\SNIP{Hybrids-Paper-Statements:thm:gs-rep-memI-0}{%
\isakeywordONE{thm}\isamarkupfalse%
\ gs{\isacharunderscore}{\kern0pt}rep{\isacharunderscore}{\kern0pt}memI%
\isanewline%
}%
\SNIP{Hybrids-Paper-Statements:thm:gs-rep-memI-1}{%
\isa{{\isasymlbrakk}\isavar{{\isasymGamma}}\ {\isasymturnstile}\ \isafree{sS}\ \isavar{a}{\isacharsemicolon}{\kern0pt}\ \isavar{{\isasymGamma}}\ {\isasymturnstile}\ \isaconst{sBall}\ \isavar{a}\ {\isacharparenleft}{\kern0pt}\isactrlbold {\isasymlambda}\isafree{sS}\ {\isacharparenleft}{\kern0pt}{\isacharparenleft}{\kern0pt}{\isasymupharpoonleft}\isavar{f}{\isacharparenright}{\kern0pt}\ \isactrlbold {\isasymcdot}\ \isactrlbold v\isactrlsub {\isadigit{0}}{\isacharparenright}{\kern0pt}{\isacharparenright}{\kern0pt}{\isacharsemicolon}{\kern0pt}\ \isavar{{\isasymGamma}}\ {\isasymturnstile}\ \isafree{sMem}\ \isavar{x}\ \isavar{a}{\isasymrbrakk}\ {\isasymLongrightarrow}\ \isavar{{\isasymGamma}}\ {\isasymturnstile}\ \isafree{sMem}\ {\isacharparenleft}{\kern0pt}\isavar{f}\ \isactrlbold {\isasymcdot}\ \isavar{x}{\isacharparenright}{\kern0pt}\ {\isacharparenleft}{\kern0pt}\isafree{sRep}\ \isavar{a}\ \isavar{f}{\isacharparenright}{\kern0pt}}%
}%
\SNIP{Hybrids-Paper-Statements:context:gset-rep-0}{%
\isakeywordONE{context}\isamarkupfalse%
\ gset{\isacharunderscore}{\kern0pt}rep%
}%
\SNIP{Hybrids-Paper-Statements:thm:gs-rep-S+1-0}{%
\isakeywordONE{thm}\isamarkupfalse%
\ gs{\isacharunderscore}{\kern0pt}rep{\isacharunderscore}{\kern0pt}S%
\isanewline%
}%
\SNIP{Hybrids-Paper-Statements:thm:gs-rep-S+1-1}{%
\isa{{\isasymlbrakk}\isavar{{\isasymGamma}}\ {\isasymturnstile}\ \isafree{sS}\ \isavar{a}{\isacharsemicolon}{\kern0pt}\ \isavar{{\isasymGamma}}\ {\isasymturnstile}\ \isaconst{sBall}\ \isavar{a}\ {\isacharparenleft}{\kern0pt}\isactrlbold {\isasymlambda}\isafree{sS}\ {\isacharparenleft}{\kern0pt}{\isacharparenleft}{\kern0pt}{\isasymupharpoonleft}\isavar{f}{\isacharparenright}{\kern0pt}\ \isactrlbold {\isasymcdot}\ \isactrlbold v\isactrlsub {\isadigit{0}}{\isacharparenright}{\kern0pt}{\isacharparenright}{\kern0pt}{\isasymrbrakk}\ {\isasymLongrightarrow}\ \isavar{{\isasymGamma}}\ {\isasymturnstile}\ \isafree{sS}\ {\isacharparenleft}{\kern0pt}\isafree{sRep}\ \isavar{a}\ \isavar{f}{\isacharparenright}{\kern0pt}}%
}%
\SNIP{Hybrids-Paper-Statements:thm:gs-rep-memD+1-0}{%
\isakeywordONE{thm}\isamarkupfalse%
\ gs{\isacharunderscore}{\kern0pt}rep{\isacharunderscore}{\kern0pt}memD%
\isanewline%
}%
\SNIP{Hybrids-Paper-Statements:thm:gs-rep-memD+1-1}{%
\isa{{\isasymlbrakk}\isavar{{\isasymGamma}}\ {\isasymturnstile}\ \isafree{sS}\ \isavar{a}{\isacharsemicolon}{\kern0pt}\ \isavar{{\isasymGamma}}\ {\isasymturnstile}\ \isaconst{sBall}\ \isavar{a}\ {\isacharparenleft}{\kern0pt}\isactrlbold {\isasymlambda}\isafree{sS}\ {\isacharparenleft}{\kern0pt}{\isacharparenleft}{\kern0pt}{\isasymupharpoonleft}\isavar{f}{\isacharparenright}{\kern0pt}\ \isactrlbold {\isasymcdot}\ \isactrlbold v\isactrlsub {\isadigit{0}}{\isacharparenright}{\kern0pt}{\isacharparenright}{\kern0pt}{\isacharsemicolon}{\kern0pt}\ \isavar{{\isasymGamma}}\ {\isasymturnstile}\ \isafree{sMem}\ \isavar{y}\ {\isacharparenleft}{\kern0pt}\isafree{sRep}\ \isavar{a}\ \isavar{f}{\isacharparenright}{\kern0pt}{\isasymrbrakk}\ {\isasymLongrightarrow}\ \isavar{{\isasymGamma}}\ {\isasymturnstile}\ \isaconst{sBex}\ \isavar{a}\ {\isacharparenleft}{\kern0pt}\isactrlbold {\isasymlambda}\isafree{sEq}\ {\isacharparenleft}{\kern0pt}{\isasymupharpoonleft}\isavar{y}{\isacharparenright}{\kern0pt}\ {\isacharparenleft}{\kern0pt}{\isacharparenleft}{\kern0pt}{\isasymupharpoonleft}\isavar{f}{\isacharparenright}{\kern0pt}\ \isactrlbold {\isasymcdot}\ \isactrlbold v\isactrlsub {\isadigit{0}}{\isacharparenright}{\kern0pt}{\isacharparenright}{\kern0pt}}%
}%
\SNIP{Hybrids-Paper-Statements:thm:gs-rep-memI+1-0}{%
\isakeywordONE{thm}\isamarkupfalse%
\ gs{\isacharunderscore}{\kern0pt}rep{\isacharunderscore}{\kern0pt}memI%
\isanewline%
}%
\SNIP{Hybrids-Paper-Statements:thm:gs-rep-memI+1-1}{%
\isa{{\isasymlbrakk}\isavar{{\isasymGamma}}\ {\isasymturnstile}\ \isafree{sS}\ \isavar{a}{\isacharsemicolon}{\kern0pt}\ \isavar{{\isasymGamma}}\ {\isasymturnstile}\ \isaconst{sBall}\ \isavar{a}\ {\isacharparenleft}{\kern0pt}\isactrlbold {\isasymlambda}\isafree{sS}\ {\isacharparenleft}{\kern0pt}{\isacharparenleft}{\kern0pt}{\isasymupharpoonleft}\isavar{f}{\isacharparenright}{\kern0pt}\ \isactrlbold {\isasymcdot}\ \isactrlbold v\isactrlsub {\isadigit{0}}{\isacharparenright}{\kern0pt}{\isacharparenright}{\kern0pt}{\isacharsemicolon}{\kern0pt}\ \isavar{{\isasymGamma}}\ {\isasymturnstile}\ \isafree{sMem}\ \isavar{x}\ \isavar{a}{\isasymrbrakk}\ {\isasymLongrightarrow}\ \isavar{{\isasymGamma}}\ {\isasymturnstile}\ \isafree{sMem}\ {\isacharparenleft}{\kern0pt}\isavar{f}\ \isactrlbold {\isasymcdot}\ \isavar{x}{\isacharparenright}{\kern0pt}\ {\isacharparenleft}{\kern0pt}\isafree{sRep}\ \isavar{a}\ \isavar{f}{\isacharparenright}{\kern0pt}}%
}%
\SNIP{Hybrids-Paper-Statements:context:gsetW-sati-0}{%
\isakeywordONE{context}\isamarkupfalse%
\ gsetW{\isacharunderscore}{\kern0pt}sati%
}%
\SNIP{Hybrids-Paper-Statements:thm:gs-sati-0}{%
\isakeywordONE{thm}\isamarkupfalse%
\ gs{\isacharunderscore}{\kern0pt}sati%
\isanewline%
}%
\SNIP{Hybrids-Paper-Statements:thm:gs-sati-1}{%
\isa{\isavar{{\isasymGamma}}\ {\isasymturnstile}\ \isafree{sAll}\ {\isacharparenleft}{\kern0pt}\isactrlbold {\isasymlambda}{\isacharparenleft}{\kern0pt}{\isacharparenleft}{\kern0pt}{\isasymupharpoonleft}\isavar{f}{\isacharparenright}{\kern0pt}\ \isactrlbold {\isasymcdot}\ \isactrlbold v\isactrlsub {\isadigit{0}}\ \isactrlbold B{\isacharparenright}{\kern0pt}{\isacharparenright}{\kern0pt}\ {\isasymLongrightarrow}\ \isavar{{\isasymGamma}}\ {\isasymturnstile}\ \isafree{sAll}\ \isavar{f}\ \isactrlbold B}%
}%
\SNIP{Hybrids-Paper-Statements:thm:gz-dec-ms-0}{%
\isakeywordONE{thm}\isamarkupfalse%
\ gz{\isacharunderscore}{\kern0pt}dec{\isacharunderscore}{\kern0pt}ms%
\isanewline%
}%
\SNIP{Hybrids-Paper-Statements:thm:gz-dec-ms-1}{%
\isa{{\isasymlbrakk}\isaconst{pure{\isacharunderscore}{\kern0pt}fm}\ {\isacharparenleft}{\kern0pt}\isaconst{length}\ \isavar{ts}\ {\isacharplus}{\kern0pt}\ \isavar{k}{\isacharparenright}{\kern0pt}\ \isavar{{\isasymphi}}{\isacharsemicolon}{\kern0pt}\ \isaconst{wfcW}\ \isafree{W}\ \isavar{{\isasymDelta}}{\isacharsemicolon}{\kern0pt}\ {\isasymAnd}\isabound{t}{\isachardot}{\kern0pt}\ \isabound{t}\ {\isasymin}\ \isaconst{set}\ \isavar{ts}\ {\isasymLongrightarrow}\ \isavar{{\isasymDelta}}\ {\isasymturnstile}\ \isafree{sS}\ \isabound{t}{\isacharsemicolon}{\kern0pt}\ {\isasymAnd}\isabound{i}{\isachardot}{\kern0pt}\ \isabound{i}\ {\isacharless}{\kern0pt}\ \isavar{k}\ {\isasymLongrightarrow}\ \isavar{{\isasymDelta}}\ {\isasymturnstile}\ \isafree{sS}\ {\isacharparenleft}{\kern0pt}\isaconst{trmVar}\ \isabound{i}{\isacharparenright}{\kern0pt}{\isasymrbrakk}\ {\isasymLongrightarrow}\ \isavar{{\isasymDelta}}\ {\isasymturnstile}\ \isaconst{gzms}\ \isavar{ts}\ {\isasymdownharpoonleft}\ \isavar{{\isasymphi}}\ \isactrlbold B}%
}%
\SNIP{Hybrids-Paper-Statements:context:gset-sati-0}{%
\isakeywordONE{context}\isamarkupfalse%
\ gset{\isacharunderscore}{\kern0pt}sati%
}%
\SNIP{Hybrids-Paper-Statements:thm:gs-sati+1-0}{%
\isakeywordONE{thm}\isamarkupfalse%
\ gs{\isacharunderscore}{\kern0pt}sati%
\isanewline%
}%
\SNIP{Hybrids-Paper-Statements:thm:gs-sati+1-1}{%
\isa{\isavar{{\isasymGamma}}\ {\isasymturnstile}\ \isafree{sAll}\ {\isacharparenleft}{\kern0pt}\isactrlbold {\isasymlambda}{\isacharparenleft}{\kern0pt}{\isacharparenleft}{\kern0pt}{\isasymupharpoonleft}\isavar{f}{\isacharparenright}{\kern0pt}\ \isactrlbold {\isasymcdot}\ \isactrlbold v\isactrlsub {\isadigit{0}}\ \isactrlbold B{\isacharparenright}{\kern0pt}{\isacharparenright}{\kern0pt}\ {\isasymLongrightarrow}\ \isavar{{\isasymGamma}}\ {\isasymturnstile}\ \isafree{sAll}\ \isavar{f}\ \isactrlbold B}%
}%
\SNIP{Hybrids-Paper-Statements:thm:gz-dec-ms+1-0}{%
\isakeywordONE{thm}\isamarkupfalse%
\ gz{\isacharunderscore}{\kern0pt}dec{\isacharunderscore}{\kern0pt}ms%
\isanewline%
}%
\SNIP{Hybrids-Paper-Statements:thm:gz-dec-ms+1-1}{%
\isa{{\isasymlbrakk}\isaconst{pure{\isacharunderscore}{\kern0pt}fm}\ {\isacharparenleft}{\kern0pt}\isaconst{length}\ \isavar{ts}\ {\isacharplus}{\kern0pt}\ \isavar{k}{\isacharparenright}{\kern0pt}\ \isavar{{\isasymphi}}{\isacharsemicolon}{\kern0pt}\ \isaconst{wfc}\ \isavar{{\isasymDelta}}{\isacharsemicolon}{\kern0pt}\ {\isasymAnd}\isabound{t}{\isachardot}{\kern0pt}\ \isabound{t}\ {\isasymin}\ \isaconst{set}\ \isavar{ts}\ {\isasymLongrightarrow}\ \isavar{{\isasymDelta}}\ {\isasymturnstile}\ \isafree{sS}\ \isabound{t}{\isacharsemicolon}{\kern0pt}\ {\isasymAnd}\isabound{i}{\isachardot}{\kern0pt}\ \isabound{i}\ {\isacharless}{\kern0pt}\ \isavar{k}\ {\isasymLongrightarrow}\ \isavar{{\isasymDelta}}\ {\isasymturnstile}\ \isafree{sS}\ {\isacharparenleft}{\kern0pt}\isaconst{trmVar}\ \isabound{i}{\isacharparenright}{\kern0pt}{\isasymrbrakk}\ {\isasymLongrightarrow}\ \isavar{{\isasymDelta}}\ {\isasymturnstile}\ \isaconst{gzms}\ \isavar{ts}\ {\isasymdownharpoonleft}\ \isavar{{\isasymphi}}\ \isactrlbold B}%
}%
\SNIP{Hybrids-Paper-Statements:context:gset-sep-0}{%
\isakeywordONE{context}\isamarkupfalse%
\ gset{\isacharunderscore}{\kern0pt}sep%
}%
\SNIP{Hybrids-Paper-Statements:thm:gs-sep-S+1-0}{%
\isakeywordONE{thm}\isamarkupfalse%
\ gs{\isacharunderscore}{\kern0pt}sep{\isacharunderscore}{\kern0pt}S%
\isanewline%
}%
\SNIP{Hybrids-Paper-Statements:thm:gs-sep-S+1-1}{%
\isa{{\isasymlbrakk}\isavar{{\isasymGamma}}\ {\isasymturnstile}\ \isafree{sS}\ \isavar{a}{\isacharsemicolon}{\kern0pt}\ \isavar{{\isasymGamma}}\ {\isasymturnstile}\ \isaconst{sBall}\ \isavar{a}\ {\isacharparenleft}{\kern0pt}\isactrlbold {\isasymlambda}{\isacharparenleft}{\kern0pt}{\isacharparenleft}{\kern0pt}{\isasymupharpoonleft}\isavar{f}{\isacharparenright}{\kern0pt}\ \isactrlbold {\isasymcdot}\ \isactrlbold v\isactrlsub {\isadigit{0}}\ \isactrlbold B{\isacharparenright}{\kern0pt}{\isacharparenright}{\kern0pt}{\isasymrbrakk}\ {\isasymLongrightarrow}\ \isavar{{\isasymGamma}}\ {\isasymturnstile}\ \isafree{sS}\ {\isacharparenleft}{\kern0pt}\isafree{sSep}\ \isavar{a}\ \isavar{f}{\isacharparenright}{\kern0pt}}%
}%
\SNIP{Hybrids-Paper-Statements:context:gsetW-ext-bati-0}{%
\isakeywordONE{context}\isamarkupfalse%
\ gsetW{\isacharunderscore}{\kern0pt}ext{\isacharunderscore}{\kern0pt}bati%
}%
\SNIP{Hybrids-Paper-Statements:thm:gs-zf-ext-bati-0}{%
\isakeywordONE{thm}\isamarkupfalse%
\ gs{\isacharunderscore}{\kern0pt}zf{\isacharunderscore}{\kern0pt}ext{\isacharunderscore}{\kern0pt}bati%
\isanewline%
}%
\SNIP{Hybrids-Paper-Statements:thm:gs-zf-ext-bati-1}{%
\isa{\isavar{{\isasymGamma}}\ {\isasymturnstile}\ \isafree{sAll}\ {\isacharparenleft}{\kern0pt}\isactrlbold {\isasymlambda}\isafree{sAll}\ {\isacharparenleft}{\kern0pt}\isactrlbold {\isasymlambda}{\isacharparenleft}{\kern0pt}\isafree{sAll}\ {\isacharparenleft}{\kern0pt}\isactrlbold {\isasymlambda}{\isacharparenleft}{\kern0pt}\isafree{sMem}\ \isactrlbold v\isactrlsub {\isadigit{0}}\ {\isacharparenleft}{\kern0pt}\isaconst{trmVar}\ {\isadigit{2}}{\isacharparenright}{\kern0pt}\ \isactrlbold {\isasymlongleftrightarrow}\ \isafree{sMem}\ \isactrlbold v\isactrlsub {\isadigit{0}}\ {\isacharparenleft}{\kern0pt}\isaconst{trmVar}\ {\isadigit{1}}{\isacharparenright}{\kern0pt}{\isacharparenright}{\kern0pt}{\isacharparenright}{\kern0pt}\ \isactrlbold {\isasymlongrightarrow}\ \isafree{sEq}\ {\isacharparenleft}{\kern0pt}\isaconst{trmVar}\ {\isadigit{1}}{\isacharparenright}{\kern0pt}\ \isactrlbold v\isactrlsub {\isadigit{0}}{\isacharparenright}{\kern0pt}{\isacharparenright}{\kern0pt}{\isacharparenright}{\kern0pt}}%
}%
\SNIP{Hybrids-Paper-Statements:context:gset-ext-bati-0}{%
\isakeywordONE{context}\isamarkupfalse%
\ gset{\isacharunderscore}{\kern0pt}ext{\isacharunderscore}{\kern0pt}bati%
}%
\SNIP{Hybrids-Paper-Statements:thm:gs-zf-ext-bati+1-0}{%
\isakeywordONE{thm}\isamarkupfalse%
\ gs{\isacharunderscore}{\kern0pt}zf{\isacharunderscore}{\kern0pt}ext{\isacharunderscore}{\kern0pt}bati%
\isanewline%
}%
\SNIP{Hybrids-Paper-Statements:thm:gs-zf-ext-bati+1-1}{%
\isa{\isavar{{\isasymGamma}}\ {\isasymturnstile}\ \isafree{sAll}\ {\isacharparenleft}{\kern0pt}\isactrlbold {\isasymlambda}\isafree{sAll}\ {\isacharparenleft}{\kern0pt}\isactrlbold {\isasymlambda}{\isacharparenleft}{\kern0pt}\isafree{sAll}\ {\isacharparenleft}{\kern0pt}\isactrlbold {\isasymlambda}{\isacharparenleft}{\kern0pt}\isafree{sMem}\ \isactrlbold v\isactrlsub {\isadigit{0}}\ {\isacharparenleft}{\kern0pt}\isaconst{trmVar}\ {\isadigit{2}}{\isacharparenright}{\kern0pt}\ \isactrlbold {\isasymlongleftrightarrow}\ \isafree{sMem}\ \isactrlbold v\isactrlsub {\isadigit{0}}\ {\isacharparenleft}{\kern0pt}\isaconst{trmVar}\ {\isadigit{1}}{\isacharparenright}{\kern0pt}{\isacharparenright}{\kern0pt}{\isacharparenright}{\kern0pt}\ \isactrlbold {\isasymlongrightarrow}\ \isafree{sEq}\ {\isacharparenleft}{\kern0pt}\isaconst{trmVar}\ {\isadigit{1}}{\isacharparenright}{\kern0pt}\ \isactrlbold v\isactrlsub {\isadigit{0}}{\isacharparenright}{\kern0pt}{\isacharparenright}{\kern0pt}{\isacharparenright}{\kern0pt}}%
}%
\SNIP{Hybrids-Paper-Statements:context:gzf-hf-0}{%
\isakeywordONE{context}\isamarkupfalse%
\ gzf{\isacharunderscore}{\kern0pt}hf%
}%
\SNIP{Hybrids-Paper-Statements:thm:gz-allB+1-0}{%
\isakeywordONE{thm}\isamarkupfalse%
\ gz{\isacharunderscore}{\kern0pt}allB%
\isanewline%
}%
\SNIP{Hybrids-Paper-Statements:thm:gz-allB+1-1}{%
\isa{{\isasymlbrakk}\isaconst{wfc}\ \isavar{{\isasymDelta}}{\isacharsemicolon}{\kern0pt}\ \isaconst{wft}\ \isavar{b}{\isacharsemicolon}{\kern0pt}\ {\isasymAnd}\isabound{{\isasymDelta}{\isacharprime}{\kern0pt}}\ \isabound{y}{\isachardot}{\kern0pt}\ {\isasymlbrakk}\isaconst{wfc}\ \isabound{{\isasymDelta}{\isacharprime}{\kern0pt}}{\isacharsemicolon}{\kern0pt}\ {\isasymAnd}\isabound{{\isasymphi}}{\isachardot}{\kern0pt}\ \isavar{{\isasymDelta}}\ {\isasymturnstile}\ \isabound{{\isasymphi}}\ {\isasymLongrightarrow}\ \isabound{{\isasymDelta}{\isacharprime}{\kern0pt}}\ {\isasymturnstile}\ \isabound{{\isasymphi}}{\isacharsemicolon}{\kern0pt}\ \isabound{{\isasymDelta}{\isacharprime}{\kern0pt}}\ {\isasymturnstile}\ \isafree{sS}\ \isabound{y}{\isasymrbrakk}\ {\isasymLongrightarrow}\ \isabound{{\isasymDelta}{\isacharprime}{\kern0pt}}\ {\isasymturnstile}\ \isaconst{gzms}\ {\isacharbrackleft}{\kern0pt}\isabound{y}{\isacharbrackright}{\kern0pt}\ {\isasymdownharpoonleft}\ \isavar{b}\ \isactrlbold B{\isasymrbrakk}\ {\isasymLongrightarrow}\ \isavar{{\isasymDelta}}\ {\isasymturnstile}\ \isafree{sAll}\ {\isacharparenleft}{\kern0pt}\isactrlbold {\isasymlambda}{\isacharparenleft}{\kern0pt}{\isacharparenleft}{\kern0pt}{\isasymupharpoonleft}{\isacharparenleft}{\kern0pt}\isactrlbold {\isasymlambda}\isavar{b}{\isacharparenright}{\kern0pt}{\isacharparenright}{\kern0pt}\ \isactrlbold {\isasymcdot}\ \isactrlbold v\isactrlsub {\isadigit{0}}\ \isactrlbold B{\isacharparenright}{\kern0pt}{\isacharparenright}{\kern0pt}}%
}%
\SNIP{Hybrids-Paper-Statements:thm:gz-ballB+1-0}{%
\isakeywordONE{thm}\isamarkupfalse%
\ gz{\isacharunderscore}{\kern0pt}ballB%
\isanewline%
}%
\SNIP{Hybrids-Paper-Statements:thm:gz-ballB+1-1}{%
\isa{{\isasymlbrakk}\isaconst{wfc}\ \isavar{{\isasymDelta}}{\isacharsemicolon}{\kern0pt}\ \isavar{{\isasymDelta}}\ {\isasymturnstile}\ \isafree{sS}\ \isavar{a}{\isacharsemicolon}{\kern0pt}\ \isaconst{wft}\ \isavar{b}{\isacharsemicolon}{\kern0pt}\ {\isasymAnd}\isabound{{\isasymDelta}{\isacharprime}{\kern0pt}}\ \isabound{x}{\isachardot}{\kern0pt}\ {\isasymlbrakk}\isaconst{wfc}\ \isabound{{\isasymDelta}{\isacharprime}{\kern0pt}}{\isacharsemicolon}{\kern0pt}\ {\isasymAnd}\isabound{{\isasymphi}}{\isachardot}{\kern0pt}\ \isavar{{\isasymDelta}}\ {\isasymturnstile}\ \isabound{{\isasymphi}}\ {\isasymLongrightarrow}\ \isabound{{\isasymDelta}{\isacharprime}{\kern0pt}}\ {\isasymturnstile}\ \isabound{{\isasymphi}}{\isacharsemicolon}{\kern0pt}\ \isabound{{\isasymDelta}{\isacharprime}{\kern0pt}}\ {\isasymturnstile}\ \isafree{sS}\ \isabound{x}{\isacharsemicolon}{\kern0pt}\ \isabound{{\isasymDelta}{\isacharprime}{\kern0pt}}\ {\isasymturnstile}\ \isafree{sMem}\ \isabound{x}\ \isavar{a}{\isasymrbrakk}\ {\isasymLongrightarrow}\ \isabound{{\isasymDelta}{\isacharprime}{\kern0pt}}\ {\isasymturnstile}\ \isaconst{gzms}\ {\isacharbrackleft}{\kern0pt}\isabound{x}{\isacharbrackright}{\kern0pt}\ {\isasymdownharpoonleft}\ \isavar{b}\ \isactrlbold B{\isasymrbrakk}\ {\isasymLongrightarrow}\ \isavar{{\isasymDelta}}\ {\isasymturnstile}\ \isaconst{sBall}\ \isavar{a}\ {\isacharparenleft}{\kern0pt}\isactrlbold {\isasymlambda}{\isacharparenleft}{\kern0pt}{\isacharparenleft}{\kern0pt}{\isasymupharpoonleft}{\isacharparenleft}{\kern0pt}\isactrlbold {\isasymlambda}\isavar{b}{\isacharparenright}{\kern0pt}{\isacharparenright}{\kern0pt}\ \isactrlbold {\isasymcdot}\ \isactrlbold v\isactrlsub {\isadigit{0}}\ \isactrlbold B{\isacharparenright}{\kern0pt}{\isacharparenright}{\kern0pt}}%
}%
\SNIP{Hybrids-Paper-Statements:thm:gz-rep-inst+1-0}{%
\isakeywordONE{thm}\isamarkupfalse%
\ gz{\isacharunderscore}{\kern0pt}rep{\isacharunderscore}{\kern0pt}inst%
\isanewline%
}%
\SNIP{Hybrids-Paper-Statements:thm:gz-rep-inst+1-1}{%
\isa{{\isasymlbrakk}\isaconst{wfc}\ \isavar{{\isasymGamma}}{\isacharsemicolon}{\kern0pt}\ \isaconst{pure{\isacharunderscore}{\kern0pt}fm}\ {\isacharparenleft}{\kern0pt}\isaconst{Suc}\ {\isacharparenleft}{\kern0pt}\isaconst{Suc}\ \isavar{k}{\isacharparenright}{\kern0pt}{\isacharparenright}{\kern0pt}\ \isavar{{\isasympsi}}{\isacharsemicolon}{\kern0pt}\ {\isasymAnd}\isabound{i}{\isachardot}{\kern0pt}\ \isabound{i}\ {\isacharless}{\kern0pt}\ \isavar{k}\ {\isasymLongrightarrow}\ \isafree{sS}\ {\isacharparenleft}{\kern0pt}\isaconst{trmVar}\ \isabound{i}{\isacharparenright}{\kern0pt}\ {\isacharbar}{\kern0pt}{\isasymin}{\isacharbar}{\kern0pt}\ \isavar{{\isasymGamma}}{\isasymrbrakk}\ {\isasymLongrightarrow}\ \isavar{{\isasymGamma}}\ {\isasymturnstile}\ \isaconst{gz{\isacharunderscore}{\kern0pt}rep{\isacharunderscore}{\kern0pt}tau}\ \isavar{{\isasympsi}}}%
}%
\SNIP{Hybrids-Paper-Statements:thm:gz-sepD+1-0}{%
\isakeywordONE{thm}\isamarkupfalse%
\ gz{\isacharunderscore}{\kern0pt}sepD%
\isanewline%
}%
\SNIP{Hybrids-Paper-Statements:thm:gz-sepD+1-1}{%
\isa{{\isasymlbrakk}\isavar{{\isasymDelta}}\ {\isasymturnstile}\ \isafree{sS}\ \isavar{A}{\isacharsemicolon}{\kern0pt}\ \isavar{{\isasymDelta}}\ {\isasymturnstile}\ \isaconst{sBall}\ \isavar{A}\ {\isacharparenleft}{\kern0pt}\isactrlbold {\isasymlambda}{\isacharparenleft}{\kern0pt}{\isacharparenleft}{\kern0pt}{\isasymupharpoonleft}{\isacharparenleft}{\kern0pt}\isactrlbold {\isasymlambda}\isavar{b}{\isacharparenright}{\kern0pt}{\isacharparenright}{\kern0pt}\ \isactrlbold {\isasymcdot}\ \isactrlbold v\isactrlsub {\isadigit{0}}\ \isactrlbold B{\isacharparenright}{\kern0pt}{\isacharparenright}{\kern0pt}{\isacharsemicolon}{\kern0pt}\ \isavar{{\isasymDelta}}\ {\isasymturnstile}\ \isafree{sMem}\ \isavar{x}\ {\isacharparenleft}{\kern0pt}\isafree{sSep}\ \isavar{A}\ {\isacharparenleft}{\kern0pt}\isactrlbold {\isasymlambda}\isavar{b}{\isacharparenright}{\kern0pt}{\isacharparenright}{\kern0pt}{\isacharsemicolon}{\kern0pt}\ \isavar{{\isasymDelta}}\ {\isasymturnstile}\ \isafree{sS}\ \isavar{x}{\isasymrbrakk}\ {\isasymLongrightarrow}\ \isavar{{\isasymDelta}}\ {\isasymturnstile}\ \isafree{sMem}\ \isavar{x}\ \isavar{A}\isasep\isanewline%
}%
\SNIP{Hybrids-Paper-Statements:thm:gz-sepD+1-2}{%
{\isasymlbrakk}\isavar{{\isasymDelta}}\ {\isasymturnstile}\ \isafree{sS}\ \isavar{A}{\isacharsemicolon}{\kern0pt}\ \isavar{{\isasymDelta}}\ {\isasymturnstile}\ \isaconst{sBall}\ \isavar{A}\ {\isacharparenleft}{\kern0pt}\isactrlbold {\isasymlambda}{\isacharparenleft}{\kern0pt}{\isacharparenleft}{\kern0pt}{\isasymupharpoonleft}{\isacharparenleft}{\kern0pt}\isactrlbold {\isasymlambda}\isavar{b}{\isacharparenright}{\kern0pt}{\isacharparenright}{\kern0pt}\ \isactrlbold {\isasymcdot}\ \isactrlbold v\isactrlsub {\isadigit{0}}\ \isactrlbold B{\isacharparenright}{\kern0pt}{\isacharparenright}{\kern0pt}{\isacharsemicolon}{\kern0pt}\ \isavar{{\isasymDelta}}\ {\isasymturnstile}\ \isafree{sMem}\ \isavar{x}\ {\isacharparenleft}{\kern0pt}\isafree{sSep}\ \isavar{A}\ {\isacharparenleft}{\kern0pt}\isactrlbold {\isasymlambda}\isavar{b}{\isacharparenright}{\kern0pt}{\isacharparenright}{\kern0pt}{\isacharsemicolon}{\kern0pt}\ \isavar{{\isasymDelta}}\ {\isasymturnstile}\ \isafree{sS}\ \isavar{x}{\isasymrbrakk}\ {\isasymLongrightarrow}\ \isavar{{\isasymDelta}}\ {\isasymturnstile}\ \isaconst{gzms}\ {\isacharbrackleft}{\kern0pt}\isavar{x}{\isacharbrackright}{\kern0pt}\ {\isasymdownharpoonleft}\ \isavar{b}}%
}%
\SNIP{Hybrids-Paper-Statements:thm:gz-sepI+1-0}{%
\isakeywordONE{thm}\isamarkupfalse%
\ gz{\isacharunderscore}{\kern0pt}sepI%
\isanewline%
}%
\SNIP{Hybrids-Paper-Statements:thm:gz-sepI+1-1}{%
\isa{{\isasymlbrakk}\isavar{{\isasymDelta}}\ {\isasymturnstile}\ \isafree{sS}\ \isavar{A}{\isacharsemicolon}{\kern0pt}\ \isavar{{\isasymDelta}}\ {\isasymturnstile}\ \isaconst{sBall}\ \isavar{A}\ {\isacharparenleft}{\kern0pt}\isactrlbold {\isasymlambda}{\isacharparenleft}{\kern0pt}{\isacharparenleft}{\kern0pt}{\isasymupharpoonleft}{\isacharparenleft}{\kern0pt}\isactrlbold {\isasymlambda}\isavar{b}{\isacharparenright}{\kern0pt}{\isacharparenright}{\kern0pt}\ \isactrlbold {\isasymcdot}\ \isactrlbold v\isactrlsub {\isadigit{0}}\ \isactrlbold B{\isacharparenright}{\kern0pt}{\isacharparenright}{\kern0pt}{\isacharsemicolon}{\kern0pt}\ \isavar{{\isasymDelta}}\ {\isasymturnstile}\ \isafree{sMem}\ \isavar{x}\ \isavar{A}{\isacharsemicolon}{\kern0pt}\ \isavar{{\isasymDelta}}\ {\isasymturnstile}\ \isaconst{gzms}\ {\isacharbrackleft}{\kern0pt}\isavar{x}{\isacharbrackright}{\kern0pt}\ {\isasymdownharpoonleft}\ \isavar{b}{\isacharsemicolon}{\kern0pt}\ \isavar{{\isasymDelta}}\ {\isasymturnstile}\ \isafree{sS}\ \isavar{x}{\isasymrbrakk}\ {\isasymLongrightarrow}\ \isavar{{\isasymDelta}}\ {\isasymturnstile}\ \isafree{sMem}\ \isavar{x}\ {\isacharparenleft}{\kern0pt}\isafree{sSep}\ \isavar{A}\ {\isacharparenleft}{\kern0pt}\isactrlbold {\isasymlambda}\isavar{b}{\isacharparenright}{\kern0pt}{\isacharparenright}{\kern0pt}}%
}%
\SNIP{Hybrids-Paper-Statements:context:gz-det-0}{%
\isakeywordONE{context}\isamarkupfalse%
\ gz{\isacharunderscore}{\kern0pt}det%
}%
\SNIP{Hybrids-Paper-Statements:thm:gz-det-excl+1-0}{%
\isakeywordONE{thm}\isamarkupfalse%
\ gz{\isacharunderscore}{\kern0pt}det{\isacharunderscore}{\kern0pt}excl%
\isanewline%
}%
\SNIP{Hybrids-Paper-Statements:thm:gz-det-excl+1-1}{%
\isa{\isafree{gzh}\ \isavar{{\isasymrho}}\ \isavar{t}\ \isavar{w}\ {\isasymLongrightarrow}\ {\isacharparenleft}{\kern0pt}{\isasymforall}\isabound{w{\isacharprime}{\kern0pt}}{\isachardot}{\kern0pt}\ \isafree{gzh}\ \isavar{{\isasymrho}}\ \isavar{t}\ \isabound{w{\isacharprime}{\kern0pt}}\ {\isasymlongrightarrow}\ \isabound{w{\isacharprime}{\kern0pt}}\ {\isacharequal}{\kern0pt}\ \isavar{w}{\isacharparenright}{\kern0pt}\ {\isasymand}\ {\isacharparenleft}{\kern0pt}{\isasymforall}\isabound{r}{\isachardot}{\kern0pt}\ {\isasymnot}\ \isafree{gzv}\ \isavar{{\isasymrho}}\ \isavar{t}\ \isabound{r}{\isacharparenright}{\kern0pt}\isasep\isanewline%
}%
\SNIP{Hybrids-Paper-Statements:thm:gz-det-excl+1-2}{%
\isafree{gzv}\ \isavar{{\isasymrho}}\ \isavar{t}\ \isavar{r}\ {\isasymLongrightarrow}\ {\isacharparenleft}{\kern0pt}{\isasymforall}\isabound{r{\isacharprime}{\kern0pt}}{\isachardot}{\kern0pt}\ \isafree{gzv}\ \isavar{{\isasymrho}}\ \isavar{t}\ \isabound{r{\isacharprime}{\kern0pt}}\ {\isasymlongrightarrow}\ \isabound{r{\isacharprime}{\kern0pt}}\ {\isacharequal}{\kern0pt}\ \isavar{r}{\isacharparenright}{\kern0pt}\ {\isasymand}\ {\isacharparenleft}{\kern0pt}{\isasymforall}\isabound{w}{\isachardot}{\kern0pt}\ {\isasymnot}\ \isafree{gzh}\ \isavar{{\isasymrho}}\ \isavar{t}\ \isabound{w}{\isacharparenright}{\kern0pt}}%
}%
\SNIP{Hybrids-Paper-Statements:thm:gzv-unique+1-0}{%
\isakeywordONE{thm}\isamarkupfalse%
\ gzv{\isacharunderscore}{\kern0pt}unique%
\isanewline%
}%
\SNIP{Hybrids-Paper-Statements:thm:gzv-unique+1-1}{%
\isa{{\isasymlbrakk}\isafree{gzv}\ \isavar{{\isasymrho}}\ \isavar{t}\ \isavar{r}{\isacharsemicolon}{\kern0pt}\ \isafree{gzv}\ \isavar{{\isasymrho}}\ \isavar{t}\ \isavar{r{\isacharprime}{\kern0pt}}{\isasymrbrakk}\ {\isasymLongrightarrow}\ \isavar{r{\isacharprime}{\kern0pt}}\ {\isacharequal}{\kern0pt}\ \isavar{r}}%
}%
\SNIP{Hybrids-Paper-Statements:context:cl-allE-0}{%
\isakeywordONE{context}\isamarkupfalse%
\ cl{\isacharunderscore}{\kern0pt}allE%
}%
\SNIP{Hybrids-Paper-Statements:thm:ir-allE+5-0}{%
\isakeywordONE{thm}\isamarkupfalse%
\ ir{\isacharunderscore}{\kern0pt}allE%
\isanewline%
}%
\SNIP{Hybrids-Paper-Statements:thm:ir-allE+5-1}{%
\isa{\isavar{{\isasymGamma}}\ {\isasymturnstile}\ \isafree{trmAll}\ \isavar{b}\ {\isasymLongrightarrow}\ {\isasymupharpoonleft}\isavar{{\isasymGamma}}\ {\isasymturnstile}\ {\isacharbrackleft}{\kern0pt}{\isadigit{0}}\ {\isasymmapsto}\ \isavar{a}{\isacharbrackright}{\kern0pt}\ {\isasymdownharpoonright}\ \isavar{b}}%
}%
\SNIP{Hybrids-Paper-Statements:context:ga-allE-0}{%
\isakeywordONE{context}\isamarkupfalse%
\ ga{\isacharunderscore}{\kern0pt}allE%
}%
\SNIP{Hybrids-Paper-Statements:thm:ir-allE+6-0}{%
\isakeywordONE{thm}\isamarkupfalse%
\ ir{\isacharunderscore}{\kern0pt}allE%
\isanewline%
}%
\SNIP{Hybrids-Paper-Statements:thm:ir-allE+6-1}{%
\isa{{\isasymlbrakk}\isavar{{\isasymGamma}}\ {\isasymturnstile}\ \isafree{trmAll}\ \isavar{c}{\isacharsemicolon}{\kern0pt}\ \isavar{{\isasymGamma}}\ {\isasymturnstile}\ \isavar{a}\ \isactrlbold N{\isasymrbrakk}\ {\isasymLongrightarrow}\ {\isasymupharpoonleft}\isavar{{\isasymGamma}}\ {\isasymturnstile}\ {\isacharbrackleft}{\kern0pt}{\isadigit{0}}{\isasymZpinj}{\isasymupharpoonleft}\isavar{a}{\isacharbrackright}{\kern0pt}\isavar{c}}%
}%
\SNIP{Hybrids-Paper-Statements:context:gd-allE-0}{%
\isakeywordONE{context}\isamarkupfalse%
\ gd{\isacharunderscore}{\kern0pt}allE%
}%
\SNIP{Hybrids-Paper-Statements:thm:ir-allE+7-0}{%
\isakeywordONE{thm}\isamarkupfalse%
\ ir{\isacharunderscore}{\kern0pt}allE%
\isanewline%
}%
\SNIP{Hybrids-Paper-Statements:thm:ir-allE+7-1}{%
\isa{{\isasymlbrakk}\isavar{{\isasymGamma}}\ {\isasymturnstile}\ \isafree{trmAll}\ \isavar{b}{\isacharsemicolon}{\kern0pt}\ \isavar{{\isasymGamma}}\ {\isasymturnstile}\ \isavar{a}\ \isactrlbold O{\isasymrbrakk}\ {\isasymLongrightarrow}\ {\isasymupharpoonleft}\isavar{{\isasymGamma}}\ {\isasymturnstile}\ {\isacharbrackleft}{\kern0pt}{\isadigit{0}}\ {\isasymmapsto}\ {\isasymupharpoonleft}\isavar{a}{\isacharbrackright}{\kern0pt}\ {\isasymdownharpoonright}\ \isavar{b}}%
}%
\SNIP{Hybrids-Paper-Statements:context:cl-allI-0}{%
\isakeywordONE{context}\isamarkupfalse%
\ cl{\isacharunderscore}{\kern0pt}allI%
}%
\SNIP{Hybrids-Paper-Statements:thm:ir-allI+5-0}{%
\isakeywordONE{thm}\isamarkupfalse%
\ ir{\isacharunderscore}{\kern0pt}allI%
\isanewline%
}%
\SNIP{Hybrids-Paper-Statements:thm:ir-allI+5-1}{%
\isa{{\isasymupharpoonleft}\isavar{{\isasymGamma}}\ {\isasymturnstile}\ \isavar{b}\ {\isasymLongrightarrow}\ \isavar{{\isasymGamma}}\ {\isasymturnstile}\ \isafree{trmAll}\ \isavar{b}}%
}%
\SNIP{Hybrids-Paper-Statements:context:ga-allI-0}{%
\isakeywordONE{context}\isamarkupfalse%
\ ga{\isacharunderscore}{\kern0pt}allI%
}%
\SNIP{Hybrids-Paper-Statements:thm:ir-allI+6-0}{%
\isakeywordONE{thm}\isamarkupfalse%
\ ir{\isacharunderscore}{\kern0pt}allI%
\isanewline%
}%
\SNIP{Hybrids-Paper-Statements:thm:ir-allI+6-1}{%
\isa{\isactrlbold v\isactrlsub {\isadigit{0}}\ \isactrlbold N\ {\isasymtriangleright}\ {\isasymupharpoonleft}\isavar{{\isasymGamma}}\ {\isasymturnstile}\ \isavar{c}\ {\isasymLongrightarrow}\ \isavar{{\isasymGamma}}\ {\isasymturnstile}\ \isafree{trmAll}\ \isavar{c}}%
}%
\SNIP{Hybrids-Paper-Statements:context:gd-allI-0}{%
\isakeywordONE{context}\isamarkupfalse%
\ gd{\isacharunderscore}{\kern0pt}allI%
}%
\SNIP{Hybrids-Paper-Statements:thm:ir-allI+7-0}{%
\isakeywordONE{thm}\isamarkupfalse%
\ ir{\isacharunderscore}{\kern0pt}allI%
\isanewline%
}%
\SNIP{Hybrids-Paper-Statements:thm:ir-allI+7-1}{%
\isa{\isactrlbold v\isactrlsub {\isadigit{0}}\ \isactrlbold O\ {\isasymtriangleright}\ {\isasymupharpoonleft}\isavar{{\isasymGamma}}\ {\isasymturnstile}\ \isavar{b}\ {\isasymLongrightarrow}\ \isavar{{\isasymGamma}}\ {\isasymturnstile}\ \isafree{trmAll}\ \isavar{b}}%
}%
\SNIP{Hybrids-Paper-Statements:context:ga-allTI-0}{%
\isakeywordONE{context}\isamarkupfalse%
\ ga{\isacharunderscore}{\kern0pt}allTI%
}%
\SNIP{Hybrids-Paper-Statements:thm:ir-allTI+2-0}{%
\isakeywordONE{thm}\isamarkupfalse%
\ ir{\isacharunderscore}{\kern0pt}allTI%
\isanewline%
}%
\SNIP{Hybrids-Paper-Statements:thm:ir-allTI+2-1}{%
\isa{\isavar{{\isasymGamma}}\ {\isasymturnstile}\ \isafree{trmAll}\ {\isacharparenleft}{\kern0pt}\isavar{b}\ \isactrlbold B{\isacharparenright}{\kern0pt}\ {\isasymLongrightarrow}\ \isavar{{\isasymGamma}}\ {\isasymturnstile}\ \isafree{trmAll}\ \isavar{b}\ \isactrlbold B}%
}%
\SNIP{Hybrids-Paper-Statements:context:ir-cut-0}{%
\isakeywordONE{context}\isamarkupfalse%
\ ir{\isacharunderscore}{\kern0pt}cut%
}%
\SNIP{Hybrids-Paper-Statements:thm:ir-cut+5-0}{%
\isakeywordONE{thm}\isamarkupfalse%
\ ir{\isacharunderscore}{\kern0pt}cut%
\isanewline%
}%
\SNIP{Hybrids-Paper-Statements:thm:ir-cut+5-1}{%
\isa{{\isasymlbrakk}\isavar{{\isasymGamma}}\ {\isasymturnstile}\ \isavar{a}{\isacharsemicolon}{\kern0pt}\ \isavar{a}\ {\isasymtriangleright}\ \isavar{{\isasymGamma}}\ {\isasymturnstile}\ \isavar{c}{\isasymrbrakk}\ {\isasymLongrightarrow}\ \isavar{{\isasymGamma}}\ {\isasymturnstile}\ \isavar{c}}%
}%
\SNIP{Hybrids-Paper-Statements:context:gd-disj-0}{%
\isakeywordONE{context}\isamarkupfalse%
\ gd{\isacharunderscore}{\kern0pt}disj%
}%
\SNIP{Hybrids-Paper-Statements:thm:ir-disjE1+5-0}{%
\isakeywordONE{thm}\isamarkupfalse%
\ ir{\isacharunderscore}{\kern0pt}disjE{\isadigit{1}}%
\isanewline%
}%
\SNIP{Hybrids-Paper-Statements:thm:ir-disjE1+5-1}{%
\isa{{\isasymlbrakk}\isavar{{\isasymGamma}}\ {\isasymturnstile}\ \isavar{a}\ \isactrlbold {\isasymor}\ \isavar{b}\ \isactrlbold T{\isacharsemicolon}{\kern0pt}\ \isavar{a}\ \isactrlbold T\ {\isasymtriangleright}\ \isavar{{\isasymGamma}}\ {\isasymturnstile}\ \isavar{c}{\isacharsemicolon}{\kern0pt}\ \isavar{b}\ \isactrlbold T\ {\isasymtriangleright}\ \isavar{{\isasymGamma}}\ {\isasymturnstile}\ \isavar{c}{\isasymrbrakk}\ {\isasymLongrightarrow}\ \isavar{{\isasymGamma}}\ {\isasymturnstile}\ \isavar{c}}%
}%
\SNIP{Hybrids-Paper-Statements:thm:ir-disjE2+4-0}{%
\isakeywordONE{thm}\isamarkupfalse%
\ ir{\isacharunderscore}{\kern0pt}disjE{\isadigit{2}}%
\isanewline%
}%
\SNIP{Hybrids-Paper-Statements:thm:ir-disjE2+4-1}{%
\isa{\isavar{{\isasymGamma}}\ {\isasymturnstile}\ \isavar{a}\ \isactrlbold {\isasymor}\ \isavar{b}\ \isactrlbold F\ {\isasymLongrightarrow}\ \isavar{{\isasymGamma}}\ {\isasymturnstile}\ \isavar{a}\ \isactrlbold F}%
}%
\SNIP{Hybrids-Paper-Statements:thm:ir-disjE3+4-0}{%
\isakeywordONE{thm}\isamarkupfalse%
\ ir{\isacharunderscore}{\kern0pt}disjE{\isadigit{3}}%
\isanewline%
}%
\SNIP{Hybrids-Paper-Statements:thm:ir-disjE3+4-1}{%
\isa{\isavar{{\isasymGamma}}\ {\isasymturnstile}\ \isavar{a}\ \isactrlbold {\isasymor}\ \isavar{b}\ \isactrlbold F\ {\isasymLongrightarrow}\ \isavar{{\isasymGamma}}\ {\isasymturnstile}\ \isavar{b}\ \isactrlbold F}%
}%
\SNIP{Hybrids-Paper-Statements:thm:ir-disjI1+5-0}{%
\isakeywordONE{thm}\isamarkupfalse%
\ ir{\isacharunderscore}{\kern0pt}disjI{\isadigit{1}}%
\isanewline%
}%
\SNIP{Hybrids-Paper-Statements:thm:ir-disjI1+5-1}{%
\isa{{\isasymlbrakk}\isavar{{\isasymGamma}}\ {\isasymturnstile}\ \isavar{a}\ \isactrlbold T{\isacharsemicolon}{\kern0pt}\ \isafree{wff}\ \isavar{b}{\isasymrbrakk}\ {\isasymLongrightarrow}\ \isavar{{\isasymGamma}}\ {\isasymturnstile}\ \isavar{a}\ \isactrlbold {\isasymor}\ \isavar{b}\ \isactrlbold T}%
}%
\SNIP{Hybrids-Paper-Statements:thm:ir-disjI2+5-0}{%
\isakeywordONE{thm}\isamarkupfalse%
\ ir{\isacharunderscore}{\kern0pt}disjI{\isadigit{2}}%
\isanewline%
}%
\SNIP{Hybrids-Paper-Statements:thm:ir-disjI2+5-1}{%
\isa{{\isasymlbrakk}\isavar{{\isasymGamma}}\ {\isasymturnstile}\ \isavar{b}\ \isactrlbold T{\isacharsemicolon}{\kern0pt}\ \isafree{wff}\ \isavar{a}{\isasymrbrakk}\ {\isasymLongrightarrow}\ \isavar{{\isasymGamma}}\ {\isasymturnstile}\ \isavar{a}\ \isactrlbold {\isasymor}\ \isavar{b}\ \isactrlbold T}%
}%
\SNIP{Hybrids-Paper-Statements:thm:ir-disjI3+4-0}{%
\isakeywordONE{thm}\isamarkupfalse%
\ ir{\isacharunderscore}{\kern0pt}disjI{\isadigit{3}}%
\isanewline%
}%
\SNIP{Hybrids-Paper-Statements:thm:ir-disjI3+4-1}{%
\isa{{\isasymlbrakk}\isavar{{\isasymGamma}}\ {\isasymturnstile}\ \isavar{a}\ \isactrlbold F{\isacharsemicolon}{\kern0pt}\ \isavar{{\isasymGamma}}\ {\isasymturnstile}\ \isavar{b}\ \isactrlbold F{\isasymrbrakk}\ {\isasymLongrightarrow}\ \isavar{{\isasymGamma}}\ {\isasymturnstile}\ \isavar{a}\ \isactrlbold {\isasymor}\ \isavar{b}\ \isactrlbold F}%
}%
\SNIP{Hybrids-Paper-Statements:context:cl-prop-disj-0}{%
\isakeywordONE{context}\isamarkupfalse%
\ cl{\isacharunderscore}{\kern0pt}prop{\isacharunderscore}{\kern0pt}disj%
}%
\SNIP{Hybrids-Paper-Statements:thm:ir-disjE2+5-0}{%
\isakeywordONE{thm}\isamarkupfalse%
\ ir{\isacharunderscore}{\kern0pt}disjE{\isadigit{2}}%
\isanewline%
}%
\SNIP{Hybrids-Paper-Statements:thm:ir-disjE2+5-1}{%
\isa{\isavar{{\isasymGamma}}\ {\isasymturnstile}\ \isactrlbold {\isasymnot}{\isacharparenleft}{\kern0pt}\isavar{a}\ \isactrlbold {\isasymor}\ \isavar{b}{\isacharparenright}{\kern0pt}\ {\isasymLongrightarrow}\ \isavar{{\isasymGamma}}\ {\isasymturnstile}\ \isactrlbold {\isasymnot}\isavar{a}}%
}%
\SNIP{Hybrids-Paper-Statements:thm:ir-disjE3+5-0}{%
\isakeywordONE{thm}\isamarkupfalse%
\ ir{\isacharunderscore}{\kern0pt}disjE{\isadigit{3}}%
\isanewline%
}%
\SNIP{Hybrids-Paper-Statements:thm:ir-disjE3+5-1}{%
\isa{\isavar{{\isasymGamma}}\ {\isasymturnstile}\ \isactrlbold {\isasymnot}{\isacharparenleft}{\kern0pt}\isavar{a}\ \isactrlbold {\isasymor}\ \isavar{b}{\isacharparenright}{\kern0pt}\ {\isasymLongrightarrow}\ \isavar{{\isasymGamma}}\ {\isasymturnstile}\ \isactrlbold {\isasymnot}\isavar{b}}%
}%
\SNIP{Hybrids-Paper-Statements:thm:ir-disjI3+5-0}{%
\isakeywordONE{thm}\isamarkupfalse%
\ ir{\isacharunderscore}{\kern0pt}disjI{\isadigit{3}}%
\isanewline%
}%
\SNIP{Hybrids-Paper-Statements:thm:ir-disjI3+5-1}{%
\isa{{\isasymlbrakk}\isavar{{\isasymGamma}}\ {\isasymturnstile}\ \isactrlbold {\isasymnot}\isavar{a}{\isacharsemicolon}{\kern0pt}\ \isavar{{\isasymGamma}}\ {\isasymturnstile}\ \isactrlbold {\isasymnot}\isavar{b}{\isasymrbrakk}\ {\isasymLongrightarrow}\ \isavar{{\isasymGamma}}\ {\isasymturnstile}\ \isactrlbold {\isasymnot}{\isacharparenleft}{\kern0pt}\isavar{a}\ \isactrlbold {\isasymor}\ \isavar{b}{\isacharparenright}{\kern0pt}}%
}%
\SNIP{Hybrids-Paper-Statements:context:cl-disj-0}{%
\isakeywordONE{context}\isamarkupfalse%
\ cl{\isacharunderscore}{\kern0pt}disj%
}%
\SNIP{Hybrids-Paper-Statements:thm:ir-disjI1+6-0}{%
\isakeywordONE{thm}\isamarkupfalse%
\ ir{\isacharunderscore}{\kern0pt}disjI{\isadigit{1}}%
\isanewline%
}%
\SNIP{Hybrids-Paper-Statements:thm:ir-disjI1+6-1}{%
\isa{\isavar{{\isasymGamma}}\ {\isasymturnstile}\ \isavar{a}\ {\isasymLongrightarrow}\ \isavar{{\isasymGamma}}\ {\isasymturnstile}\ \isavar{a}\ \isactrlbold {\isasymor}\ \isavar{b}}%
}%
\SNIP{Hybrids-Paper-Statements:thm:ir-disjI2+6-0}{%
\isakeywordONE{thm}\isamarkupfalse%
\ ir{\isacharunderscore}{\kern0pt}disjI{\isadigit{2}}%
\isanewline%
}%
\SNIP{Hybrids-Paper-Statements:thm:ir-disjI2+6-1}{%
\isa{\isavar{{\isasymGamma}}\ {\isasymturnstile}\ \isavar{b}\ {\isasymLongrightarrow}\ \isavar{{\isasymGamma}}\ {\isasymturnstile}\ \isavar{a}\ \isactrlbold {\isasymor}\ \isavar{b}}%
}%
\SNIP{Hybrids-Paper-Statements:context:cl-dnegE-0}{%
\isakeywordONE{context}\isamarkupfalse%
\ cl{\isacharunderscore}{\kern0pt}dnegE%
}%
\SNIP{Hybrids-Paper-Statements:thm:ir-dnegE+4-0}{%
\isakeywordONE{thm}\isamarkupfalse%
\ ir{\isacharunderscore}{\kern0pt}dnegE%
\isanewline%
}%
\SNIP{Hybrids-Paper-Statements:thm:ir-dnegE+4-1}{%
\isa{\isavar{{\isasymGamma}}\ {\isasymturnstile}\ \isactrlbold {\isasymnot}\isactrlbold {\isasymnot}\isavar{a}\ {\isasymLongrightarrow}\ \isavar{{\isasymGamma}}\ {\isasymturnstile}\ \isavar{a}}%
}%
\SNIP{Hybrids-Paper-Statements:context:gd-neg-0}{%
\isakeywordONE{context}\isamarkupfalse%
\ gd{\isacharunderscore}{\kern0pt}neg%
}%
\SNIP{Hybrids-Paper-Statements:thm:ir-dnegE+5-0}{%
\isakeywordONE{thm}\isamarkupfalse%
\ ir{\isacharunderscore}{\kern0pt}dnegE%
\isanewline%
}%
\SNIP{Hybrids-Paper-Statements:thm:ir-dnegE+5-1}{%
\isa{\isavar{{\isasymGamma}}\ {\isasymturnstile}\ \isactrlbold {\isasymnot}\isactrlbold {\isasymnot}\isavar{a}\ \isactrlbold T\ {\isasymLongrightarrow}\ \isavar{{\isasymGamma}}\ {\isasymturnstile}\ \isavar{a}\ \isactrlbold T}%
}%
\SNIP{Hybrids-Paper-Statements:thm:ir-dnegI+4-0}{%
\isakeywordONE{thm}\isamarkupfalse%
\ ir{\isacharunderscore}{\kern0pt}dnegI%
\isanewline%
}%
\SNIP{Hybrids-Paper-Statements:thm:ir-dnegI+4-1}{%
\isa{\isavar{{\isasymGamma}}\ {\isasymturnstile}\ \isavar{a}\ \isactrlbold T\ {\isasymLongrightarrow}\ \isavar{{\isasymGamma}}\ {\isasymturnstile}\ \isactrlbold {\isasymnot}\isactrlbold {\isasymnot}\isavar{a}\ \isactrlbold T}%
}%
\SNIP{Hybrids-Paper-Statements:context:cl-prop-neg-0}{%
\isakeywordONE{context}\isamarkupfalse%
\ cl{\isacharunderscore}{\kern0pt}prop{\isacharunderscore}{\kern0pt}neg%
}%
\SNIP{Hybrids-Paper-Statements:thm:ir-dnegI+5-0}{%
\isakeywordONE{thm}\isamarkupfalse%
\ ir{\isacharunderscore}{\kern0pt}dnegI%
\isanewline%
}%
\SNIP{Hybrids-Paper-Statements:thm:ir-dnegI+5-1}{%
\isa{\isavar{{\isasymGamma}}\ {\isasymturnstile}\ \isavar{a}\ {\isasymLongrightarrow}\ \isavar{{\isasymGamma}}\ {\isasymturnstile}\ \isactrlbold {\isasymnot}\isactrlbold {\isasymnot}\isavar{a}}%
}%
\SNIP{Hybrids-Paper-Statements:thm:ir-negE+5-0}{%
\isakeywordONE{thm}\isamarkupfalse%
\ ir{\isacharunderscore}{\kern0pt}negE%
\isanewline%
}%
\SNIP{Hybrids-Paper-Statements:thm:ir-negE+5-1}{%
\isa{{\isasymlbrakk}\isafree{wff}\ \isavar{c}{\isacharsemicolon}{\kern0pt}\ \isavar{{\isasymGamma}}\ {\isasymturnstile}\ \isactrlbold {\isasymnot}\isavar{a}{\isacharsemicolon}{\kern0pt}\ \isavar{{\isasymGamma}}\ {\isasymturnstile}\ \isavar{a}{\isasymrbrakk}\ {\isasymLongrightarrow}\ \isavar{{\isasymGamma}}\ {\isasymturnstile}\ \isavar{c}}%
}%
\SNIP{Hybrids-Paper-Statements:context:ga-eqTI-0}{%
\isakeywordONE{context}\isamarkupfalse%
\ ga{\isacharunderscore}{\kern0pt}eqTI%
}%
\SNIP{Hybrids-Paper-Statements:thm:ir-eqTI+4-0}{%
\isakeywordONE{thm}\isamarkupfalse%
\ ir{\isacharunderscore}{\kern0pt}eqTI%
\isanewline%
}%
\SNIP{Hybrids-Paper-Statements:thm:ir-eqTI+4-1}{%
\isa{{\isasymlbrakk}\isavar{{\isasymGamma}}\ {\isasymturnstile}\ \isavar{a}\ \isactrlbold N{\isacharsemicolon}{\kern0pt}\ \isavar{{\isasymGamma}}\ {\isasymturnstile}\ \isavar{b}\ \isactrlbold N{\isasymrbrakk}\ {\isasymLongrightarrow}\ \isavar{{\isasymGamma}}\ {\isasymturnstile}\ \isavar{a}\ \isactrlbold {\isacharequal}{\kern0pt}\ \isavar{b}\ \isactrlbold B}%
}%
\SNIP{Hybrids-Paper-Statements:context:ir-hyp-0}{%
\isakeywordONE{context}\isamarkupfalse%
\ ir{\isacharunderscore}{\kern0pt}hyp%
}%
\SNIP{Hybrids-Paper-Statements:thm:ir-hyp+5-0}{%
\isakeywordONE{thm}\isamarkupfalse%
\ ir{\isacharunderscore}{\kern0pt}hyp%
\isanewline%
}%
\SNIP{Hybrids-Paper-Statements:thm:ir-hyp+5-1}{%
\isa{\isafree{wff}\ \isavar{c}\ {\isasymLongrightarrow}\ \isavar{c}\ {\isasymtriangleright}\ \isavar{{\isasymGamma}}\ {\isasymturnstile}\ \isavar{c}}%
}%
\SNIP{Hybrids-Paper-Statements:context:gd-prop-minimal-0}{%
\isakeywordONE{context}\isamarkupfalse%
\ gd{\isacharunderscore}{\kern0pt}prop{\isacharunderscore}{\kern0pt}minimal%
}%
\SNIP{Hybrids-Paper-Statements:thm:ir-impTI+4-0}{%
\isakeywordONE{thm}\isamarkupfalse%
\ ir{\isacharunderscore}{\kern0pt}impTI%
\isanewline%
}%
\SNIP{Hybrids-Paper-Statements:thm:ir-impTI+4-1}{%
\isa{{\isasymlbrakk}\isavar{{\isasymGamma}}\ {\isasymturnstile}\ \isavar{p}\ \isactrlbold B{\isacharsemicolon}{\kern0pt}\ \isavar{{\isasymGamma}}\ {\isasymturnstile}\ \isavar{q}\ \isactrlbold B{\isasymrbrakk}\ {\isasymLongrightarrow}\ \isavar{{\isasymGamma}}\ {\isasymturnstile}\ \isavar{p}\ \isactrlbold {\isasymlongrightarrow}\ \isavar{q}\ \isactrlbold B}%
}%
\SNIP{Hybrids-Paper-Statements:context:gd-prop-neg-truth-0}{%
\isakeywordONE{context}\isamarkupfalse%
\ gd{\isacharunderscore}{\kern0pt}prop{\isacharunderscore}{\kern0pt}neg{\isacharunderscore}{\kern0pt}truth%
}%
\SNIP{Hybrids-Paper-Statements:thm:ir-negE+6-0}{%
\isakeywordONE{thm}\isamarkupfalse%
\ ir{\isacharunderscore}{\kern0pt}negE%
\isanewline%
}%
\SNIP{Hybrids-Paper-Statements:thm:ir-negE+6-1}{%
\isa{{\isasymlbrakk}\isafree{wff}\ \isavar{a}{\isacharsemicolon}{\kern0pt}\ \isafree{wff}\ \isavar{c}{\isasymrbrakk}\ {\isasymLongrightarrow}\ \isactrlbold {\isasymnot}\isavar{a}\ \isactrlbold T\ {\isasymtriangleright}\ \isavar{a}\ \isactrlbold T\ {\isasymtriangleright}\ \isavar{{\isasymGamma}}\ {\isasymturnstile}\ \isavar{c}}%
}%
\SNIP{Hybrids-Paper-Statements:context:gd-prop-neg-type-0}{%
\isakeywordONE{context}\isamarkupfalse%
\ gd{\isacharunderscore}{\kern0pt}prop{\isacharunderscore}{\kern0pt}neg{\isacharunderscore}{\kern0pt}type%
}%
\SNIP{Hybrids-Paper-Statements:thm:ir-negTI+4-0}{%
\isakeywordONE{thm}\isamarkupfalse%
\ ir{\isacharunderscore}{\kern0pt}negTI%
\isanewline%
}%
\SNIP{Hybrids-Paper-Statements:thm:ir-negTI+4-1}{%
\isa{\isavar{{\isasymGamma}}\ {\isasymturnstile}\ \isavar{a}\ \isactrlbold B\ {\isasymLongrightarrow}\ \isavar{{\isasymGamma}}\ {\isasymturnstile}\ \isactrlbold {\isasymnot}\isavar{a}\ \isactrlbold B}%
}%
\SNIP{Hybrids-Paper-Statements:context:ga-not-allE-0}{%
\isakeywordONE{context}\isamarkupfalse%
\ ga{\isacharunderscore}{\kern0pt}not{\isacharunderscore}{\kern0pt}allE%
}%
\SNIP{Hybrids-Paper-Statements:thm:ir-not-allE+4-0}{%
\isakeywordONE{thm}\isamarkupfalse%
\ ir{\isacharunderscore}{\kern0pt}not{\isacharunderscore}{\kern0pt}allE%
\isanewline%
}%
\SNIP{Hybrids-Paper-Statements:thm:ir-not-allE+4-1}{%
\isa{{\isasymlbrakk}\isavar{{\isasymGamma}}\ {\isasymturnstile}\ \isactrlbold {\isasymnot}\isafree{trmAll}\ \isavar{b}{\isacharsemicolon}{\kern0pt}\ \isactrlbold v\isactrlsub {\isadigit{0}}\ \isactrlbold N\ {\isasymtriangleright}\ \isactrlbold {\isasymnot}\isavar{b}\ {\isasymtriangleright}\ {\isasymupharpoonleft}\isavar{{\isasymGamma}}\ {\isasymturnstile}\ {\isasymupharpoonleft}\isavar{c}{\isasymrbrakk}\ {\isasymLongrightarrow}\ \isavar{{\isasymGamma}}\ {\isasymturnstile}\ \isavar{c}}%
}%
\SNIP{Hybrids-Paper-Statements:context:ga-not-allI-0}{%
\isakeywordONE{context}\isamarkupfalse%
\ ga{\isacharunderscore}{\kern0pt}not{\isacharunderscore}{\kern0pt}allI%
}%
\SNIP{Hybrids-Paper-Statements:thm:ir-not-allI+4-0}{%
\isakeywordONE{thm}\isamarkupfalse%
\ ir{\isacharunderscore}{\kern0pt}not{\isacharunderscore}{\kern0pt}allI%
\isanewline%
}%
\SNIP{Hybrids-Paper-Statements:thm:ir-not-allI+4-1}{%
\isa{{\isasymlbrakk}\isavar{{\isasymGamma}}\ {\isasymturnstile}\ \isavar{a}\ \isactrlbold N{\isacharsemicolon}{\kern0pt}\ {\isasymupharpoonleft}\isavar{{\isasymGamma}}\ {\isasymturnstile}\ {\isacharbrackleft}{\kern0pt}{\isadigit{0}}{\isasymZpinj}{\isasymupharpoonleft}\isavar{a}{\isacharbrackright}{\kern0pt}{\isacharparenleft}{\kern0pt}\isactrlbold {\isasymnot}\isavar{b}{\isacharparenright}{\kern0pt}{\isasymrbrakk}\ {\isasymLongrightarrow}\ \isavar{{\isasymGamma}}\ {\isasymturnstile}\ \isactrlbold {\isasymnot}\isafree{trmAll}\ \isavar{b}}%
}%
\SNIP{Hybrids-Paper-Statements:context:ga-sub1-0}{%
\isakeywordONE{context}\isamarkupfalse%
\ ga{\isacharunderscore}{\kern0pt}sub{\isadigit{1}}%
}%
\SNIP{Hybrids-Paper-Statements:thm:ir-sub1+5-0}{%
\isakeywordONE{thm}\isamarkupfalse%
\ ir{\isacharunderscore}{\kern0pt}sub{\isadigit{1}}%
\isanewline%
}%
\SNIP{Hybrids-Paper-Statements:thm:ir-sub1+5-1}{%
\isa{{\isasymlbrakk}\isavar{{\isasymGamma}}\ {\isasymturnstile}\ \isavar{c}{\isacharsemicolon}{\kern0pt}\ {\isasymemptyset}\ {\isasymturnstile}\ \isavar{s}\ \isactrlbold N{\isasymrbrakk}\ {\isasymLongrightarrow}\ {\isacharbrackleft}{\kern0pt}\isavar{v}{\isasymZpinj}\isavar{s}{\isacharbrackright}{\kern0pt}\isavar{{\isasymGamma}}\ {\isasymturnstile}\ {\isacharbrackleft}{\kern0pt}\isavar{v}{\isasymZpinj}\isavar{s}{\isacharbrackright}{\kern0pt}\isavar{c}}%
}%
\SNIP{Hybrids-Paper-Statements:context:ga-subf-0}{%
\isakeywordONE{context}\isamarkupfalse%
\ ga{\isacharunderscore}{\kern0pt}subf%
}%
\SNIP{Hybrids-Paper-Statements:thm:ir-subf+5-0}{%
\isakeywordONE{thm}\isamarkupfalse%
\ ir{\isacharunderscore}{\kern0pt}subf%
\isanewline%
}%
\SNIP{Hybrids-Paper-Statements:thm:ir-subf+5-1}{%
\isa{{\isasymlbrakk}\isavar{{\isasymGamma}}\ {\isasymturnstile}\ \isavar{c}{\isacharsemicolon}{\kern0pt}\ {\isasymforall}\isabound{i}{\isasymin}\isaconst{subf{\isacharunderscore}{\kern0pt}vdom}\ \isavar{f}{\isachardot}{\kern0pt}\ {\isasymemptyset}\ {\isasymturnstile}\ \isavar{f}\ \isabound{i}\ \isactrlbold N{\isasymrbrakk}\ {\isasymLongrightarrow}\ \isavar{f}\ {\isasymdownharpoonleft}\ \isavar{{\isasymGamma}}\ {\isasymturnstile}\ \isavar{f}\ {\isasymdownharpoonleft}\ \isavar{c}}%
}%
\SNIP{Hybrids-Paper-Statements:context:ca-nat-suc-ne0-0}{%
\isakeywordONE{context}\isamarkupfalse%
\ ca{\isacharunderscore}{\kern0pt}nat{\isacharunderscore}{\kern0pt}suc{\isacharunderscore}{\kern0pt}ne{\isadigit{0}}%
}%
\SNIP{Hybrids-Paper-Statements:thm:ir-suc-ne0+4-0}{%
\isakeywordONE{thm}\isamarkupfalse%
\ ir{\isacharunderscore}{\kern0pt}suc{\isacharunderscore}{\kern0pt}ne{\isadigit{0}}%
\isanewline%
}%
\SNIP{Hybrids-Paper-Statements:thm:ir-suc-ne0+4-1}{%
\isa{\isavar{{\isasymGamma}}\ {\isasymturnstile}\ \isactrlbold S\ \isavar{a}\ \isactrlbold {\isasymnoteq}\ \isactrlbold {\isadigit{0}}}%
}%
\SNIP{Hybrids-Paper-Statements:context:ga-nat-suc-ne0-0}{%
\isakeywordONE{context}\isamarkupfalse%
\ ga{\isacharunderscore}{\kern0pt}nat{\isacharunderscore}{\kern0pt}suc{\isacharunderscore}{\kern0pt}ne{\isadigit{0}}%
}%
\SNIP{Hybrids-Paper-Statements:thm:ir-suc-ne0+5-0}{%
\isakeywordONE{thm}\isamarkupfalse%
\ ir{\isacharunderscore}{\kern0pt}suc{\isacharunderscore}{\kern0pt}ne{\isadigit{0}}%
\isanewline%
}%
\SNIP{Hybrids-Paper-Statements:thm:ir-suc-ne0+5-1}{%
\isa{\isavar{{\isasymGamma}}\ {\isasymturnstile}\ \isavar{a}\ \isactrlbold N\ {\isasymLongrightarrow}\ \isavar{{\isasymGamma}}\ {\isasymturnstile}\ \isactrlbold S\ \isavar{a}\ \isactrlbold {\isasymnoteq}\ \isactrlbold {\isadigit{0}}}%
}%
\SNIP{Hybrids-Paper-Statements:context:nat-axioms-rules-0}{%
\isakeywordONE{context}\isamarkupfalse%
\ nat{\isacharunderscore}{\kern0pt}axioms{\isacharunderscore}{\kern0pt}rules%
}%
\SNIP{Hybrids-Paper-Statements:thm:ir-suc-ne0+6-0}{%
\isakeywordONE{thm}\isamarkupfalse%
\ ir{\isacharunderscore}{\kern0pt}suc{\isacharunderscore}{\kern0pt}ne{\isadigit{0}}%
\isanewline%
}%
\SNIP{Hybrids-Paper-Statements:thm:ir-suc-ne0+6-1}{%
\isa{\isavar{{\isasymGamma}}\ {\isasymturnstile}\ \isactrlbold S\ \isavar{a}\ \isactrlbold {\isasymnoteq}\ \isactrlbold {\isadigit{0}}}%
}%
\SNIP{Hybrids-Paper-Statements:context:pga+1-0}{%
\isakeywordONE{context}\isamarkupfalse%
\ pga%
}%
\SNIP{Hybrids-Paper-Statements:thm:ir-suc-ne0+7-0}{%
\isakeywordONE{thm}\isamarkupfalse%
\ ir{\isacharunderscore}{\kern0pt}suc{\isacharunderscore}{\kern0pt}ne{\isadigit{0}}%
\isanewline%
}%
\SNIP{Hybrids-Paper-Statements:thm:ir-suc-ne0+7-1}{%
\isa{\isavar{{\isasymGamma}}\ {\isasymturnstile}\ \isavar{a}\ \isactrlbold N\ {\isasymLongrightarrow}\ \isavar{{\isasymGamma}}\ {\isasymturnstile}\ \isactrlbold S\ \isavar{a}\ \isactrlbold {\isasymnoteq}\ \isactrlbold {\isadigit{0}}}%
}%
\SNIP{Hybrids-Paper-Statements:thm:n2pr-derives+2-0}{%
\isakeywordONE{thm}\isamarkupfalse%
\ n{\isadigit{2}}pr{\isacharunderscore}{\kern0pt}derives%
\isanewline%
}%
\SNIP{Hybrids-Paper-Statements:thm:n2pr-derives+2-1}{%
\isa{\isaconst{n{\isadigit{2}}pr}\ {\isacharparenleft}{\kern0pt}{\isasymlambda}\isabound{x}\ \isabound{y}{\isachardot}{\kern0pt}\ {\isasymlbrace}\isaconst{try{\isacharunderscore}{\kern0pt}rule}\ \isaconst{derives}\ \isabound{x}\ \isabound{y}{\isasymrbrace}{\isacharparenright}{\kern0pt}}%
}%
\SNIP{Hybrids-Paper-Statements:context:bga-0}{%
\isakeywordONE{context}\isamarkupfalse%
\ bga%
}%
\SNIP{Hybrids-Paper-Statements:thm:n2pr-derives+3-0}{%
\isakeywordONE{thm}\isamarkupfalse%
\ n{\isadigit{2}}pr{\isacharunderscore}{\kern0pt}derives%
\isanewline%
}%
\SNIP{Hybrids-Paper-Statements:thm:n2pr-derives+3-1}{%
\isa{\isaconst{n{\isadigit{2}}pr}\ {\isacharparenleft}{\kern0pt}{\isasymlambda}\isabound{x}\ \isabound{y}{\isachardot}{\kern0pt}\ {\isasymlbrace}\isaconst{try{\isacharunderscore}{\kern0pt}rule}\ \isaconst{derives}\ \isabound{x}\ \isabound{y}{\isasymrbrace}{\isacharparenright}{\kern0pt}}%
}%
\SNIP{Hybrids-Paper-Statements:context:gmsa-xpi-0}{%
\isakeywordONE{context}\isamarkupfalse%
\ gmsa{\isacharunderscore}{\kern0pt}xpi%
}%
\SNIP{Hybrids-Paper-Statements:thm:s-appE+1-0}{%
\isakeywordONE{thm}\isamarkupfalse%
\ s{\isacharunderscore}{\kern0pt}appE%
\isanewline%
}%
\SNIP{Hybrids-Paper-Statements:thm:s-appE+1-1}{%
\isa{{\isasymlbrakk}\isafree{sE}\ \isavar{{\isasymDelta}}\ \isavar{w}\ {\isacharparenleft}{\kern0pt}\isafree{tPi}\ \isavar{X}\ \isavar{Y}{\isacharparenright}{\kern0pt}{\isacharsemicolon}{\kern0pt}\ \isafree{sE}\ \isavar{{\isasymDelta}}\ \isavar{x}\ \isavar{X}{\isacharsemicolon}{\kern0pt}\ \isafree{sT}\ \isavar{{\isasymDelta}}\ {\isacharparenleft}{\kern0pt}\isafree{stT}\ {\isacharparenleft}{\kern0pt}\isaconst{case{\isacharunderscore}{\kern0pt}nat}\ \isavar{x}\ \isafree{sVr}{\isacharparenright}{\kern0pt}\ \isavar{Y}{\isacharparenright}{\kern0pt}{\isasymrbrakk}\ {\isasymLongrightarrow}\ \isafree{sE}\ \isavar{{\isasymDelta}}\ {\isacharparenleft}{\kern0pt}\isafree{tApp}\ \isavar{w}\ \isavar{x}{\isacharparenright}{\kern0pt}\ {\isacharparenleft}{\kern0pt}\isafree{stT}\ {\isacharparenleft}{\kern0pt}\isaconst{case{\isacharunderscore}{\kern0pt}nat}\ \isavar{x}\ \isafree{sVr}{\isacharparenright}{\kern0pt}\ \isavar{Y}{\isacharparenright}{\kern0pt}}%
}%
\SNIP{Hybrids-Paper-Statements:thm:s-appEq+1-0}{%
\isakeywordONE{thm}\isamarkupfalse%
\ s{\isacharunderscore}{\kern0pt}appEq%
\isanewline%
}%
\SNIP{Hybrids-Paper-Statements:thm:s-appEq+1-1}{%
\isa{{\isasymlbrakk}\isafree{sEE}\ \isavar{{\isasymDelta}}\ \isavar{w}\ \isavar{w{\isacharprime}{\kern0pt}}\ {\isacharparenleft}{\kern0pt}\isafree{tPi}\ \isavar{X}\ \isavar{Y}{\isacharparenright}{\kern0pt}{\isacharsemicolon}{\kern0pt}\ \isafree{sEE}\ \isavar{{\isasymDelta}}\ \isavar{x}\ \isavar{x{\isacharprime}{\kern0pt}}\ \isavar{X}{\isacharsemicolon}{\kern0pt}\ \isafree{sT}\ \isavar{{\isasymDelta}}\ {\isacharparenleft}{\kern0pt}\isafree{stT}\ {\isacharparenleft}{\kern0pt}\isaconst{case{\isacharunderscore}{\kern0pt}nat}\ \isavar{x}\ \isafree{sVr}{\isacharparenright}{\kern0pt}\ \isavar{Y}{\isacharparenright}{\kern0pt}{\isasymrbrakk}\ {\isasymLongrightarrow}\ \isafree{sEE}\ \isavar{{\isasymDelta}}\ {\isacharparenleft}{\kern0pt}\isafree{tApp}\ \isavar{w}\ \isavar{x}{\isacharparenright}{\kern0pt}\ {\isacharparenleft}{\kern0pt}\isafree{tApp}\ \isavar{w{\isacharprime}{\kern0pt}}\ \isavar{x{\isacharprime}{\kern0pt}}{\isacharparenright}{\kern0pt}\ {\isacharparenleft}{\kern0pt}\isafree{stT}\ {\isacharparenleft}{\kern0pt}\isaconst{case{\isacharunderscore}{\kern0pt}nat}\ \isavar{x}\ \isafree{sVr}{\isacharparenright}{\kern0pt}\ \isavar{Y}{\isacharparenright}{\kern0pt}}%
}%
\SNIP{Hybrids-Paper-Statements:thm:s-beta+1-0}{%
\isakeywordONE{thm}\isamarkupfalse%
\ s{\isacharunderscore}{\kern0pt}beta%
\isanewline%
}%
\SNIP{Hybrids-Paper-Statements:thm:s-beta+1-1}{%
\isa{{\isasymlbrakk}\isafree{sE}\ \isavar{{\isasymDelta}}\ \isavar{x}\ \isavar{X}{\isacharsemicolon}{\kern0pt}\ \isafree{sE}\ {\isacharparenleft}{\kern0pt}\isafree{sExt}\ \isavar{X}\ \isavar{{\isasymDelta}}{\isacharparenright}{\kern0pt}\ \isavar{y}\ \isavar{Y}{\isacharsemicolon}{\kern0pt}\ \isafree{sT}\ \isavar{{\isasymDelta}}\ {\isacharparenleft}{\kern0pt}\isafree{stT}\ {\isacharparenleft}{\kern0pt}\isaconst{case{\isacharunderscore}{\kern0pt}nat}\ \isavar{x}\ \isafree{sVr}{\isacharparenright}{\kern0pt}\ \isavar{Y}{\isacharparenright}{\kern0pt}{\isasymrbrakk}\ {\isasymLongrightarrow}\ \isafree{sEE}\ \isavar{{\isasymDelta}}\ {\isacharparenleft}{\kern0pt}\isafree{tApp}\ {\isacharparenleft}{\kern0pt}\isafree{tLam}\ \isavar{X}\ \isavar{y}{\isacharparenright}{\kern0pt}\ \isavar{x}{\isacharparenright}{\kern0pt}\ {\isacharparenleft}{\kern0pt}\isafree{stO}\ {\isacharparenleft}{\kern0pt}\isaconst{case{\isacharunderscore}{\kern0pt}nat}\ \isavar{x}\ \isafree{sVr}{\isacharparenright}{\kern0pt}\ \isavar{y}{\isacharparenright}{\kern0pt}\ {\isacharparenleft}{\kern0pt}\isafree{stT}\ {\isacharparenleft}{\kern0pt}\isaconst{case{\isacharunderscore}{\kern0pt}nat}\ \isavar{x}\ \isafree{sVr}{\isacharparenright}{\kern0pt}\ \isavar{Y}{\isacharparenright}{\kern0pt}}%
}%
\SNIP{Hybrids-Paper-Statements:setup:c8ca30e4bbd94eae+2-0-0}{%
hps{\isacharunderscore}{\kern0pt}prefer\ {\isacharbrackleft}{\kern0pt}{\isachardoublequote}{\kern0pt}gma{\isacharunderscore}{\kern0pt}ex{\isacharunderscore}{\kern0pt}A{\isadigit{0}}{\isachardoublequote}{\kern0pt}{\isacharcomma}{\kern0pt}\ {\isachardoublequote}{\kern0pt}gpg{\isacharunderscore}{\kern0pt}ctl{\isacharunderscore}{\kern0pt}idf{\isachardoublequote}{\kern0pt}{\isacharcomma}{\kern0pt}\ {\isachardoublequote}{\kern0pt}gmd{\isacharunderscore}{\kern0pt}NN{\isachardoublequote}{\kern0pt}{\isacharbrackright}{\kern0pt}%
}%
\SNIP{Hybrids-Paper-Statements:setup:c8ca30e4bbd94eae+2-0}{%
\isakeywordONE{setup}\isamarkupfalse%
\ {\Cartouche{Hybrids-Paper-Statements:setup:c8ca30e4bbd94eae+2}{0}{0}}%
\endisatagML
{\isafoldML}%
\isadelimML%
}%
\SNIP{Hybrids-Paper-Statements:context:rga+16-0}{%
\isakeywordONE{context}\isamarkupfalse%
\ rga%
}%
\SNIP{Hybrids-Paper-Statements:thm:fgw-D-dom-all-0}{%
\isakeywordONE{thm}\isamarkupfalse%
\ fgw{\isacharunderscore}{\kern0pt}D{\isacharunderscore}{\kern0pt}dom{\isacharunderscore}{\kern0pt}all%
\isanewline%
}%
\SNIP{Hybrids-Paper-Statements:thm:fgw-D-dom-all-1}{%
\isa{{\isasymexists}\isabound{m{\isadigit{0}}}{\isachardot}{\kern0pt}\ {\isasymforall}\isabound{m}{\isasymge}\isabound{m{\isadigit{0}}}{\isachardot}{\kern0pt}\ \isaconst{fgwF}\ \isavar{{\isasymalpha}}\ \isabound{m}\ {\isacharless}{\kern0pt}\ \isaconst{fgwD}\ \isabound{m}}%
}%
\SNIP{Hybrids-Paper-Statements:thm:fgw-class-0}{%
\isakeywordONE{thm}\isamarkupfalse%
\ fgw{\isacharunderscore}{\kern0pt}class%
\isanewline%
}%
\SNIP{Hybrids-Paper-Statements:thm:fgw-class-1}{%
\isa{{\isacharparenleft}{\kern0pt}{\isasymforall}\isabound{{\isasymphi}}{\isachardot}{\kern0pt}\ \isaconst{fgwTot}\ \isabound{{\isasymphi}}\ {\isasymlongrightarrow}\ {\isacharparenleft}{\kern0pt}{\isasymexists}\isabound{{\isasymalpha}}{\isachardot}{\kern0pt}\ \isaconst{veb{\isacharunderscore}{\kern0pt}valid}\ \isabound{{\isasymalpha}}\ {\isasymand}\ \isaconst{veb{\isacharunderscore}{\kern0pt}lt}\ \isabound{{\isasymalpha}}\ \isaconst{vWW}\ {\isasymand}\ {\isacharparenleft}{\kern0pt}{\isasymforall}\isabound{m}{\isachardot}{\kern0pt}\ \isabound{{\isasymphi}}\ \isabound{m}\ {\isasymle}\ \isaconst{fgwF}\ \isabound{{\isasymalpha}}\ \isabound{m}{\isacharparenright}{\kern0pt}{\isacharparenright}{\kern0pt}{\isacharparenright}{\kern0pt}\ {\isasymand}\ {\isacharparenleft}{\kern0pt}{\isasymforall}\isabound{{\isasymalpha}}{\isachardot}{\kern0pt}\ \isaconst{veb{\isacharunderscore}{\kern0pt}valid}\ \isabound{{\isasymalpha}}\ {\isasymlongrightarrow}\ \isaconst{veb{\isacharunderscore}{\kern0pt}lt}\ \isabound{{\isasymalpha}}\ \isaconst{vWW}\ {\isasymlongrightarrow}\ \isaconst{fgwTot}\ {\isacharparenleft}{\kern0pt}\isaconst{fgwF}\ \isabound{{\isasymalpha}}{\isacharparenright}{\kern0pt}{\isacharparenright}{\kern0pt}}%
}%
\SNIP{Hybrids-Paper-Statements:thm:fgw-tot-bound-0}{%
\isakeywordONE{thm}\isamarkupfalse%
\ fgw{\isacharunderscore}{\kern0pt}tot{\isacharunderscore}{\kern0pt}bound%
\isanewline%
}%
\SNIP{Hybrids-Paper-Statements:thm:fgw-tot-bound-1}{%
\isa{{\isasymlbrakk}\isaconst{Syntax{\isacharunderscore}{\kern0pt}Term{\isachardot}{\kern0pt}closed}\ \isavar{f}{\isacharsemicolon}{\kern0pt}\ {\isasymemptyset}\ {\isasymturnstile}\ \isactrlbold A\ \isactrlbold {\isasymcdot}\ {\isacharparenleft}{\kern0pt}\isactrlbold {\isasymlambda}{\isacharparenleft}{\kern0pt}\isavar{f}\ \isactrlbold {\isasymcdot}\ \isactrlbold v\isactrlsub {\isadigit{0}}\ \isactrlbold N{\isacharparenright}{\kern0pt}{\isacharparenright}{\kern0pt}{\isasymrbrakk}\ {\isasymLongrightarrow}\ {\isasymexists}\isabound{{\isasymalpha}}{\isachardot}{\kern0pt}\ \isaconst{veb{\isacharunderscore}{\kern0pt}valid}\ \isabound{{\isasymalpha}}\ {\isasymand}\ \isaconst{veb{\isacharunderscore}{\kern0pt}lt}\ \isabound{{\isasymalpha}}\ \isaconst{vWW}\ {\isasymand}\ {\isacharparenleft}{\kern0pt}{\isasymforall}\isabound{m}{\isachardot}{\kern0pt}\ {\isasymexists}\isabound{v}{\isachardot}{\kern0pt}\ \isaconst{omv}\ {\isacharparenleft}{\kern0pt}\isavar{f}\ \isactrlbold {\isasymcdot}\ {\isacharparenleft}{\kern0pt}\isactrlbold n\isabound{m}{\isacharparenright}{\kern0pt}{\isacharparenright}{\kern0pt}\ \isabound{v}\ {\isasymand}\ \isabound{v}\ {\isasymle}\ \isaconst{fgwF}\ \isabound{{\isasymalpha}}\ \isabound{m}{\isacharparenright}{\kern0pt}}%
}%
\SNIP{Hybrids-Paper-Statements:setup:8aee8f4e5871446c+4-0-0}{%
hps{\isacharunderscore}{\kern0pt}prefer\ {\isacharbrackleft}{\kern0pt}{\isachardoublequote}{\kern0pt}gma{\isacharunderscore}{\kern0pt}ex{\isacharunderscore}{\kern0pt}A{\isadigit{0}}{\isachardoublequote}{\kern0pt}{\isacharcomma}{\kern0pt}\ {\isachardoublequote}{\kern0pt}gpg{\isacharunderscore}{\kern0pt}ctl{\isacharunderscore}{\kern0pt}idf{\isachardoublequote}{\kern0pt}{\isacharcomma}{\kern0pt}\ {\isachardoublequote}{\kern0pt}gpg{\isacharunderscore}{\kern0pt}ctl{\isacharunderscore}{\kern0pt}PiNN{\isachardoublequote}{\kern0pt}{\isacharbrackright}{\kern0pt}%
}%
\SNIP{Hybrids-Paper-Statements:setup:8aee8f4e5871446c+4-0}{%
\isakeywordONE{setup}\isamarkupfalse%
\ {\Cartouche{Hybrids-Paper-Statements:setup:8aee8f4e5871446c+4}{0}{0}}%
\endisatagML
{\isafoldML}%
\isadelimML%
}%
\SNIP{Hybrids-Paper-Statements:context:zf-model-core-0}{%
\isakeywordONE{context}\isamarkupfalse%
\ zf{\isacharunderscore}{\kern0pt}model{\isacharunderscore}{\kern0pt}core%
}%
\SNIP{Hybrids-Paper-Statements:thm:zqc-ext-def-0}{%
\isakeywordONE{thm}\isamarkupfalse%
\ zqc{\isacharunderscore}{\kern0pt}ext{\isacharunderscore}{\kern0pt}def%
\isanewline%
}%
\SNIP{Hybrids-Paper-Statements:thm:zqc-ext-def-1}{%
\isa{\isaconst{zqc{\isacharunderscore}{\kern0pt}ext}\ \isavar{x}\ {\isasymequiv}\ {\isacharbraceleft}{\kern0pt}\isabound{y}{\isachardot}{\kern0pt}\ \isafree{mem}\ \isabound{y}\ \isavar{x}{\isacharbraceright}{\kern0pt}}%
}%
\SNIP{Hybrids-Paper-Statements:thm:zqc-ord-def-0}{%
\isakeywordONE{thm}\isamarkupfalse%
\ zqc{\isacharunderscore}{\kern0pt}ord{\isacharunderscore}{\kern0pt}def%
\isanewline%
}%
\SNIP{Hybrids-Paper-Statements:thm:zqc-ord-def-1}{%
\isa{\isaconst{zqc{\isacharunderscore}{\kern0pt}ord}\ \isavar{x}\ {\isasymequiv}\ \isaconst{zqc{\isacharunderscore}{\kern0pt}trans}\ \isavar{x}\ {\isasymand}\ {\isacharparenleft}{\kern0pt}{\isasymforall}\isabound{y}{\isachardot}{\kern0pt}\ \isafree{mem}\ \isabound{y}\ \isavar{x}\ {\isasymlongrightarrow}\ \isaconst{zqc{\isacharunderscore}{\kern0pt}trans}\ \isabound{y}{\isacharparenright}{\kern0pt}}%
}%
\SNIP{Hybrids-Paper-Statements:thm:zqc-le-def-0}{%
\isakeywordONE{thm}\isamarkupfalse%
\ zqc{\isacharunderscore}{\kern0pt}le{\isacharunderscore}{\kern0pt}def%
\isanewline%
}%
\SNIP{Hybrids-Paper-Statements:thm:zqc-le-def-1}{%
\isa{\isaconst{zqc{\isacharunderscore}{\kern0pt}le}\ {\isasymequiv}\ {\isacharbraceleft}{\kern0pt}{\isacharparenleft}{\kern0pt}\isabound{a}{\isacharcomma}{\kern0pt}\ \isabound{b}{\isacharparenright}{\kern0pt}{\isachardot}{\kern0pt}\ \isaconst{zqc{\isacharunderscore}{\kern0pt}ord}\ \isabound{a}\ {\isasymand}\ \isaconst{zqc{\isacharunderscore}{\kern0pt}ord}\ \isabound{b}\ {\isasymand}\ {\isacharparenleft}{\kern0pt}\isafree{mem}\ \isabound{a}\ \isabound{b}\ {\isasymor}\ \isabound{a}\ {\isacharequal}{\kern0pt}\ \isabound{b}{\isacharparenright}{\kern0pt}{\isacharbraceright}{\kern0pt}}%
}%
\SNIP{Hybrids-Paper-Statements:thm:zqc-suc-def-0}{%
\isakeywordONE{thm}\isamarkupfalse%
\ zqc{\isacharunderscore}{\kern0pt}suc{\isacharunderscore}{\kern0pt}def%
\isanewline%
}%
\SNIP{Hybrids-Paper-Statements:thm:zqc-suc-def-1}{%
\isa{\isaconst{zqc{\isacharunderscore}{\kern0pt}suc}\ \isavar{a}\ {\isasymequiv}\ \isafree{muni}\ {\isacharparenleft}{\kern0pt}\isafree{mpair}\ \isavar{a}\ {\isacharparenleft}{\kern0pt}\isafree{mpair}\ \isavar{a}\ \isavar{a}{\isacharparenright}{\kern0pt}{\isacharparenright}{\kern0pt}}%
}%
\SNIP{Hybrids-Paper-Statements:thm:zqc-rk-eq-0}{%
\isakeywordONE{thm}\isamarkupfalse%
\ zqc{\isacharunderscore}{\kern0pt}rk{\isacharunderscore}{\kern0pt}eq%
\isanewline%
}%
\SNIP{Hybrids-Paper-Statements:thm:zqc-rk-eq-1}{%
\isa{\isaconst{zqc{\isacharunderscore}{\kern0pt}rk}\ \isavar{x}\ {\isacharequal}{\kern0pt}\ \isafree{muni}\ {\isacharparenleft}{\kern0pt}\isafree{mrep}\ \isavar{x}\ {\isacharparenleft}{\kern0pt}{\isasymlambda}\isabound{y}{\isachardot}{\kern0pt}\ \isaconst{zqc{\isacharunderscore}{\kern0pt}suc}\ {\isacharparenleft}{\kern0pt}\isaconst{zqc{\isacharunderscore}{\kern0pt}rk}\ \isabound{y}{\isacharparenright}{\kern0pt}{\isacharparenright}{\kern0pt}{\isacharparenright}{\kern0pt}}%
}%
\SNIP{Hybrids-Paper-Statements:thm:zqc-lev-eq-0}{%
\isakeywordONE{thm}\isamarkupfalse%
\ zqc{\isacharunderscore}{\kern0pt}lev{\isacharunderscore}{\kern0pt}eq%
\isanewline%
}%
\SNIP{Hybrids-Paper-Statements:thm:zqc-lev-eq-1}{%
\isa{\isaconst{zqc{\isacharunderscore}{\kern0pt}lev}\ \isavar{a}\ {\isacharequal}{\kern0pt}\ \isafree{muni}\ {\isacharparenleft}{\kern0pt}\isafree{mrep}\ \isavar{a}\ {\isacharparenleft}{\kern0pt}{\isasymlambda}\isabound{b}{\isachardot}{\kern0pt}\ \isafree{mpow}\ {\isacharparenleft}{\kern0pt}\isaconst{zqc{\isacharunderscore}{\kern0pt}lev}\ \isabound{b}{\isacharparenright}{\kern0pt}{\isacharparenright}{\kern0pt}{\isacharparenright}{\kern0pt}}%
}%
\SNIP{Hybrids-Paper-Statements:thm:zqc-gu-def-0}{%
\isakeywordONE{thm}\isamarkupfalse%
\ zqc{\isacharunderscore}{\kern0pt}gu{\isacharunderscore}{\kern0pt}def%
\isanewline%
}%
\SNIP{Hybrids-Paper-Statements:thm:zqc-gu-def-1}{%
\isa{\isaconst{zqc{\isacharunderscore}{\kern0pt}gu}\ \isavar{U}\ {\isasymequiv}\ \isafree{memp}\ {\isasymin}\ \isavar{U}\ {\isasymand}\ {\isacharparenleft}{\kern0pt}{\isasymforall}\isabound{x}{\isasymin}\isavar{U}{\isachardot}{\kern0pt}\ \isaconst{zqc{\isacharunderscore}{\kern0pt}ext}\ \isabound{x}\ {\isasymsubseteq}\ \isavar{U}{\isacharparenright}{\kern0pt}\ {\isasymand}\ {\isacharparenleft}{\kern0pt}{\isasymforall}\isabound{x}{\isasymin}\isavar{U}{\isachardot}{\kern0pt}\ {\isasymforall}\isabound{y}{\isasymin}\isavar{U}{\isachardot}{\kern0pt}\ \isafree{mpair}\ \isabound{x}\ \isabound{y}\ {\isasymin}\ \isavar{U}{\isacharparenright}{\kern0pt}\ {\isasymand}\ {\isacharparenleft}{\kern0pt}{\isasymforall}\isabound{x}{\isasymin}\isavar{U}{\isachardot}{\kern0pt}\ \isafree{muni}\ \isabound{x}\ {\isasymin}\ \isavar{U}\ {\isasymand}\ \isafree{mpow}\ \isabound{x}\ {\isasymin}\ \isavar{U}{\isacharparenright}{\kern0pt}\ {\isasymand}\ {\isacharparenleft}{\kern0pt}{\isasymforall}\isabound{x}{\isasymin}\isavar{U}{\isachardot}{\kern0pt}\ {\isasymforall}\isabound{f}{\isachardot}{\kern0pt}\ \isabound{f}\ {\isacharbackquote}{\kern0pt}\ \isaconst{zqc{\isacharunderscore}{\kern0pt}ext}\ \isabound{x}\ {\isasymsubseteq}\ \isavar{U}\ {\isasymlongrightarrow}\ \isafree{mrep}\ \isabound{x}\ \isabound{f}\ {\isasymin}\ \isavar{U}{\isacharparenright}{\kern0pt}}%
}%
\SNIP{Hybrids-Paper-Statements:thm:zqc-ords-def-0}{%
\isakeywordONE{thm}\isamarkupfalse%
\ zqc{\isacharunderscore}{\kern0pt}ords{\isacharunderscore}{\kern0pt}def%
\isanewline%
}%
\SNIP{Hybrids-Paper-Statements:thm:zqc-ords-def-1}{%
\isa{\isaconst{zqc{\isacharunderscore}{\kern0pt}ords}\ \isavar{U}\ {\isasymequiv}\ \isavar{U}\ {\isasyminter}\ \isaconst{Field}\ \isaconst{zqc{\isacharunderscore}{\kern0pt}le}}%
}%
\SNIP{Hybrids-Paper-Statements:thm:zqc-slim-def-0}{%
\isakeywordONE{thm}\isamarkupfalse%
\ zqc{\isacharunderscore}{\kern0pt}slim{\isacharunderscore}{\kern0pt}def%
\isanewline%
}%
\SNIP{Hybrids-Paper-Statements:thm:zqc-slim-def-1}{%
\isa{\isaconst{zqc{\isacharunderscore}{\kern0pt}slim}\ \isavar{r}\ {\isasymequiv}\ {\isasymforall}\isabound{A}{\isachardot}{\kern0pt}\ {\isacharbar}{\kern0pt}\isabound{A}{\isacharbar}{\kern0pt}\ {\isacharless}{\kern0pt}o\ \isavar{r}\ {\isasymlongrightarrow}\ {\isacharbar}{\kern0pt}\isaconst{Pow}\ \isabound{A}{\isacharbar}{\kern0pt}\ {\isacharless}{\kern0pt}o\ \isavar{r}}%
}%
\SNIP{Hybrids-Paper-Statements:thm:zqc-inacc-def-0}{%
\isakeywordONE{thm}\isamarkupfalse%
\ zqc{\isacharunderscore}{\kern0pt}inacc{\isacharunderscore}{\kern0pt}def%
\isanewline%
}%
\SNIP{Hybrids-Paper-Statements:thm:zqc-inacc-def-1}{%
\isa{\isaconst{zqc{\isacharunderscore}{\kern0pt}inacc}\ \isavar{r}\ {\isasymequiv}\ \isaconst{Card{\isacharunderscore}{\kern0pt}order}\ \isavar{r}\ {\isasymand}\ \isaconst{regularCard}\ \isavar{r}\ {\isasymand}\ \isaconst{natLeq}\ {\isacharless}{\kern0pt}o\ \isavar{r}\ {\isasymand}\ \isaconst{zqc{\isacharunderscore}{\kern0pt}slim}\ \isavar{r}}%
}%
\SNIP{Hybrids-Paper-Statements:thm:zqc-liminacc-def-0}{%
\isakeywordONE{thm}\isamarkupfalse%
\ zqc{\isacharunderscore}{\kern0pt}liminacc{\isacharunderscore}{\kern0pt}def%
\isanewline%
}%
\SNIP{Hybrids-Paper-Statements:thm:zqc-liminacc-def-1}{%
\isa{\isaconst{zqc{\isacharunderscore}{\kern0pt}liminacc}\ \isavar{r}\ {\isasymequiv}\ {\isasymforall}\isabound{a}{\isasymin}\isaconst{Field}\ \isavar{r}{\isachardot}{\kern0pt}\ {\isasymexists}\isabound{k}{\isasymin}\isaconst{Field}\ \isavar{r}{\isachardot}{\kern0pt}\ \isabound{a}\ {\isasymnoteq}\ \isabound{k}\ {\isasymand}\ {\isacharparenleft}{\kern0pt}\isabound{a}{\isacharcomma}{\kern0pt}\ \isabound{k}{\isacharparenright}{\kern0pt}\ {\isasymin}\ \isavar{r}\ {\isasymand}\ \isaconst{zqc{\isacharunderscore}{\kern0pt}inacc}\ {\isacharparenleft}{\kern0pt}\isaconst{Restr}\ \isavar{r}\ {\isacharparenleft}{\kern0pt}\isaconst{underS}\ \isavar{r}\ \isabound{k}{\isacharparenright}{\kern0pt}{\isacharparenright}{\kern0pt}}%
}%
\SNIP{Hybrids-Paper-Statements:thm:zqc-slim-any-0}{%
\isakeywordONE{thm}\isamarkupfalse%
\ zqc{\isacharunderscore}{\kern0pt}slim{\isacharunderscore}{\kern0pt}any%
\isanewline%
}%
\SNIP{Hybrids-Paper-Statements:thm:zqc-slim-any-1}{%
\isa{{\isasymlbrakk}\isaconst{zqc{\isacharunderscore}{\kern0pt}slim}\ \isavar{r}{\isacharsemicolon}{\kern0pt}\ {\isacharbar}{\kern0pt}\isavar{B}{\isacharbar}{\kern0pt}\ {\isacharless}{\kern0pt}o\ \isavar{r}{\isasymrbrakk}\ {\isasymLongrightarrow}\ {\isacharbar}{\kern0pt}\isaconst{Pow}\ \isavar{B}{\isacharbar}{\kern0pt}\ {\isacharless}{\kern0pt}o\ \isavar{r}}%
}%
\SNIP{Hybrids-Paper-Statements:context:full-zf-model-0}{%
\isakeywordONE{context}\isamarkupfalse%
\ full{\isacharunderscore}{\kern0pt}zf{\isacharunderscore}{\kern0pt}model%
}%
\SNIP{Hybrids-Paper-Statements:thm:zqc-uZ-gu-0}{%
\isakeywordONE{thm}\isamarkupfalse%
\ zqc{\isacharunderscore}{\kern0pt}uZ{\isacharunderscore}{\kern0pt}gu%
\isanewline%
}%
\SNIP{Hybrids-Paper-Statements:thm:zqc-uZ-gu-1}{%
\isa{\isaconst{gzf{\isacharunderscore}{\kern0pt}frm{\isachardot}{\kern0pt}gml{\isacharunderscore}{\kern0pt}psat}\ \isafree{mem}\ {\isacharparenleft}{\kern0pt}{\isasymlambda}{\isacharunderscore}{\kern0pt}{\isachardot}{\kern0pt}\ \isavar{u}{\isacharparenright}{\kern0pt}\ \isaconst{rga{\isachardot}{\kern0pt}gml{\isacharunderscore}{\kern0pt}uZ}\ \isaconst{True}\ {\isasymLongrightarrow}\ \isaconst{zqc{\isacharunderscore}{\kern0pt}gu}\ {\isacharparenleft}{\kern0pt}\isaconst{zqc{\isacharunderscore}{\kern0pt}ext}\ \isavar{u}{\isacharparenright}{\kern0pt}\ {\isasymand}\ \isaconst{zqc{\isacharunderscore}{\kern0pt}om}\ {\isasymin}\ \isaconst{zqc{\isacharunderscore}{\kern0pt}ext}\ \isavar{u}}%
}%
\SNIP{Hybrids-Paper-Statements:thm:zqc-full-0}{%
\isakeywordONE{thm}\isamarkupfalse%
\ zqc{\isacharunderscore}{\kern0pt}full%
\isanewline%
}%
\SNIP{Hybrids-Paper-Statements:thm:zqc-full-1}{%
\isa{\isaconst{zqc{\isacharunderscore}{\kern0pt}inacc}\ \isaconst{zqc{\isacharunderscore}{\kern0pt}le}\ {\isasymand}\ {\isacharparenleft}{\kern0pt}{\isasymforall}\isabound{x}{\isachardot}{\kern0pt}\ \isaconst{zqc{\isacharunderscore}{\kern0pt}ord}\ {\isacharparenleft}{\kern0pt}\isaconst{zqc{\isacharunderscore}{\kern0pt}rk}\ \isabound{x}{\isacharparenright}{\kern0pt}\ {\isasymand}\ \isafree{mem}\ \isabound{x}\ {\isacharparenleft}{\kern0pt}\isaconst{zqc{\isacharunderscore}{\kern0pt}lev}\ {\isacharparenleft}{\kern0pt}\isaconst{zqc{\isacharunderscore}{\kern0pt}suc}\ {\isacharparenleft}{\kern0pt}\isaconst{zqc{\isacharunderscore}{\kern0pt}rk}\ \isabound{x}{\isacharparenright}{\kern0pt}{\isacharparenright}{\kern0pt}{\isacharparenright}{\kern0pt}{\isacharparenright}{\kern0pt}\ {\isasymand}\ {\isacharparenleft}{\kern0pt}{\isasymforall}\isabound{a}{\isachardot}{\kern0pt}\ \isaconst{zqc{\isacharunderscore}{\kern0pt}ord}\ \isabound{a}\ {\isasymlongrightarrow}\ \isaconst{bij{\isacharunderscore}{\kern0pt}betw}\ \isaconst{zqc{\isacharunderscore}{\kern0pt}ext}\ {\isacharparenleft}{\kern0pt}\isaconst{zqc{\isacharunderscore}{\kern0pt}ext}\ {\isacharparenleft}{\kern0pt}\isaconst{zqc{\isacharunderscore}{\kern0pt}lev}\ {\isacharparenleft}{\kern0pt}\isaconst{zqc{\isacharunderscore}{\kern0pt}suc}\ \isabound{a}{\isacharparenright}{\kern0pt}{\isacharparenright}{\kern0pt}{\isacharparenright}{\kern0pt}\ {\isacharparenleft}{\kern0pt}\isaconst{Pow}\ {\isacharparenleft}{\kern0pt}\isaconst{zqc{\isacharunderscore}{\kern0pt}ext}\ {\isacharparenleft}{\kern0pt}\isaconst{zqc{\isacharunderscore}{\kern0pt}lev}\ \isabound{a}{\isacharparenright}{\kern0pt}{\isacharparenright}{\kern0pt}{\isacharparenright}{\kern0pt}{\isacharparenright}{\kern0pt}\ {\isasymand}\ {\isacharparenleft}{\kern0pt}{\isasymforall}\isabound{a}{\isachardot}{\kern0pt}\ \isaconst{zqc{\isacharunderscore}{\kern0pt}ord}\ \isabound{a}\ {\isasymlongrightarrow}\ \isaconst{zqc{\isacharunderscore}{\kern0pt}ext}\ {\isacharparenleft}{\kern0pt}\isaconst{zqc{\isacharunderscore}{\kern0pt}lev}\ \isabound{a}{\isacharparenright}{\kern0pt}\ {\isacharequal}{\kern0pt}\ {\isacharbraceleft}{\kern0pt}\isabound{x}{\isachardot}{\kern0pt}\ \isafree{mem}\ {\isacharparenleft}{\kern0pt}\isaconst{zqc{\isacharunderscore}{\kern0pt}rk}\ \isabound{x}{\isacharparenright}{\kern0pt}\ \isabound{a}{\isacharbraceright}{\kern0pt}{\isacharparenright}{\kern0pt}}%
}%
\SNIP{Hybrids-Paper-Statements:thm:zqc-full-slim-0}{%
\isakeywordONE{thm}\isamarkupfalse%
\ zqc{\isacharunderscore}{\kern0pt}full{\isacharunderscore}{\kern0pt}slim%
\isanewline%
}%
\SNIP{Hybrids-Paper-Statements:thm:zqc-full-slim-1}{%
\isa{{\isacharbar}{\kern0pt}\isavar{B}{\isacharbar}{\kern0pt}\ {\isacharless}{\kern0pt}o\ \isaconst{zqc{\isacharunderscore}{\kern0pt}le}\ {\isasymLongrightarrow}\ {\isacharbar}{\kern0pt}\isaconst{Pow}\ \isavar{B}{\isacharbar}{\kern0pt}\ {\isacharless}{\kern0pt}o\ \isaconst{zqc{\isacharunderscore}{\kern0pt}le}}%
}%
\SNIP{Hybrids-Paper-Statements:thm:zqc-universe-0}{%
\isakeywordONE{thm}\isamarkupfalse%
\ zqc{\isacharunderscore}{\kern0pt}universe%
\isanewline%
}%
\SNIP{Hybrids-Paper-Statements:thm:zqc-universe-1}{%
\isa{\isaconst{gzf{\isacharunderscore}{\kern0pt}frm{\isachardot}{\kern0pt}gml{\isacharunderscore}{\kern0pt}psat}\ \isafree{mem}\ {\isacharparenleft}{\kern0pt}{\isasymlambda}{\isacharunderscore}{\kern0pt}{\isachardot}{\kern0pt}\ \isavar{u}{\isacharparenright}{\kern0pt}\ \isaconst{rga{\isachardot}{\kern0pt}gml{\isacharunderscore}{\kern0pt}uZ}\ \isaconst{True}\ {\isasymLongrightarrow}\ {\isasymexists}\isabound{k}{\isachardot}{\kern0pt}\ \isaconst{zqc{\isacharunderscore}{\kern0pt}ord}\ \isabound{k}\ {\isasymand}\ \isaconst{zqc{\isacharunderscore}{\kern0pt}ext}\ \isavar{u}\ {\isacharequal}{\kern0pt}\ \isaconst{zqc{\isacharunderscore}{\kern0pt}ext}\ {\isacharparenleft}{\kern0pt}\isaconst{zqc{\isacharunderscore}{\kern0pt}lev}\ \isabound{k}{\isacharparenright}{\kern0pt}\ {\isasymand}\ \isaconst{zqc{\isacharunderscore}{\kern0pt}inacc}\ {\isacharparenleft}{\kern0pt}\isaconst{Restr}\ \isaconst{zqc{\isacharunderscore}{\kern0pt}le}\ {\isacharparenleft}{\kern0pt}\isaconst{zqc{\isacharunderscore}{\kern0pt}ext}\ \isabound{k}{\isacharparenright}{\kern0pt}{\isacharparenright}{\kern0pt}}%
}%
\SNIP{Hybrids-Paper-Statements:thm:zqc-axA-levels-0}{%
\isakeywordONE{thm}\isamarkupfalse%
\ zqc{\isacharunderscore}{\kern0pt}axA{\isacharunderscore}{\kern0pt}levels%
\isanewline%
}%
\SNIP{Hybrids-Paper-Statements:thm:zqc-axA-levels-1}{%
\isa{{\isasymlbrakk}\isaconst{gtg{\isacharunderscore}{\kern0pt}axA}\ \isafree{mem}{\isacharsemicolon}{\kern0pt}\ \isaconst{zqc{\isacharunderscore}{\kern0pt}ord}\ \isavar{a}{\isasymrbrakk}\ {\isasymLongrightarrow}\ {\isasymexists}\isabound{k}\ \isabound{u}{\isachardot}{\kern0pt}\ \isaconst{zqc{\isacharunderscore}{\kern0pt}ord}\ \isabound{k}\ {\isasymand}\ \isafree{mem}\ \isavar{a}\ \isabound{k}\ {\isasymand}\ \isaconst{gzf{\isacharunderscore}{\kern0pt}frm{\isachardot}{\kern0pt}gml{\isacharunderscore}{\kern0pt}psat}\ \isafree{mem}\ {\isacharparenleft}{\kern0pt}{\isasymlambda}{\isacharunderscore}{\kern0pt}{\isachardot}{\kern0pt}\ \isabound{u}{\isacharparenright}{\kern0pt}\ \isaconst{rga{\isachardot}{\kern0pt}gml{\isacharunderscore}{\kern0pt}uZ}\ \isaconst{True}\ {\isasymand}\ \isaconst{zqc{\isacharunderscore}{\kern0pt}ext}\ \isabound{u}\ {\isacharequal}{\kern0pt}\ \isaconst{zqc{\isacharunderscore}{\kern0pt}ext}\ {\isacharparenleft}{\kern0pt}\isaconst{zqc{\isacharunderscore}{\kern0pt}lev}\ \isabound{k}{\isacharparenright}{\kern0pt}\ {\isasymand}\ \isaconst{zqc{\isacharunderscore}{\kern0pt}inacc}\ {\isacharparenleft}{\kern0pt}\isaconst{Restr}\ \isaconst{zqc{\isacharunderscore}{\kern0pt}le}\ {\isacharparenleft}{\kern0pt}\isaconst{zqc{\isacharunderscore}{\kern0pt}ext}\ \isabound{k}{\isacharparenright}{\kern0pt}{\isacharparenright}{\kern0pt}}%
}%
\SNIP{Hybrids-Paper-Statements:thm:zqc-axA-0}{%
\isakeywordONE{thm}\isamarkupfalse%
\ zqc{\isacharunderscore}{\kern0pt}axA%
\isanewline%
}%
\SNIP{Hybrids-Paper-Statements:thm:zqc-axA-1}{%
\isa{\isaconst{gtg{\isacharunderscore}{\kern0pt}axA}\ \isafree{mem}\ {\isasymLongrightarrow}\ \isaconst{zqc{\isacharunderscore}{\kern0pt}inacc}\ \isaconst{zqc{\isacharunderscore}{\kern0pt}le}\ {\isasymand}\ \isaconst{zqc{\isacharunderscore}{\kern0pt}liminacc}\ \isaconst{zqc{\isacharunderscore}{\kern0pt}le}}%
}%
\SNIP{Hybrids-Paper-Statements:thm:zqc-chainN-0}{%
\isakeywordONE{thm}\isamarkupfalse%
\ zqc{\isacharunderscore}{\kern0pt}chainN%
\isanewline%
}%
\SNIP{Hybrids-Paper-Statements:thm:zqc-chainN-1}{%
\isa{\isaconst{gtg{\isacharunderscore}{\kern0pt}chain}\ \isafree{mem}\ \isavar{n}\ {\isasymLongrightarrow}\ {\isasymexists}\isabound{k}{\isachardot}{\kern0pt}\ {\isacharparenleft}{\kern0pt}{\isasymforall}\isabound{i}{\isacharless}{\kern0pt}\isavar{n}{\isachardot}{\kern0pt}\ \isaconst{zqc{\isacharunderscore}{\kern0pt}ord}\ {\isacharparenleft}{\kern0pt}\isabound{k}\ \isabound{i}{\isacharparenright}{\kern0pt}\ {\isasymand}\ \isaconst{zqc{\isacharunderscore}{\kern0pt}inacc}\ {\isacharparenleft}{\kern0pt}\isaconst{Restr}\ \isaconst{zqc{\isacharunderscore}{\kern0pt}le}\ {\isacharparenleft}{\kern0pt}\isaconst{zqc{\isacharunderscore}{\kern0pt}ext}\ {\isacharparenleft}{\kern0pt}\isabound{k}\ \isabound{i}{\isacharparenright}{\kern0pt}{\isacharparenright}{\kern0pt}{\isacharparenright}{\kern0pt}{\isacharparenright}{\kern0pt}\ {\isasymand}\ {\isacharparenleft}{\kern0pt}{\isasymforall}\isabound{i}{\isachardot}{\kern0pt}\ \isaconst{Suc}\ \isabound{i}\ {\isacharless}{\kern0pt}\ \isavar{n}\ {\isasymlongrightarrow}\ \isafree{mem}\ {\isacharparenleft}{\kern0pt}\isabound{k}\ \isabound{i}{\isacharparenright}{\kern0pt}\ {\isacharparenleft}{\kern0pt}\isabound{k}\ {\isacharparenleft}{\kern0pt}\isaconst{Suc}\ \isabound{i}{\isacharparenright}{\kern0pt}{\isacharparenright}{\kern0pt}{\isacharparenright}{\kern0pt}\ {\isasymand}\ {\isacharparenleft}{\kern0pt}{\isasymforall}\isabound{i}{\isacharless}{\kern0pt}\isavar{n}{\isachardot}{\kern0pt}\ {\isasymexists}\isabound{u}{\isachardot}{\kern0pt}\ \isaconst{gzf{\isacharunderscore}{\kern0pt}frm{\isachardot}{\kern0pt}gml{\isacharunderscore}{\kern0pt}psat}\ \isafree{mem}\ {\isacharparenleft}{\kern0pt}{\isasymlambda}{\isacharunderscore}{\kern0pt}{\isachardot}{\kern0pt}\ \isabound{u}{\isacharparenright}{\kern0pt}\ \isaconst{rga{\isachardot}{\kern0pt}gml{\isacharunderscore}{\kern0pt}uZ}\ \isaconst{True}\ {\isasymand}\ \isaconst{zqc{\isacharunderscore}{\kern0pt}ext}\ \isabound{u}\ {\isacharequal}{\kern0pt}\ \isaconst{zqc{\isacharunderscore}{\kern0pt}ext}\ {\isacharparenleft}{\kern0pt}\isaconst{zqc{\isacharunderscore}{\kern0pt}lev}\ {\isacharparenleft}{\kern0pt}\isabound{k}\ \isabound{i}{\isacharparenright}{\kern0pt}{\isacharparenright}{\kern0pt}{\isacharparenright}{\kern0pt}}%
}%
\SNIP{Hybrids-Paper-Statements:thm:hat-ord-def-0}{%
\isakeywordONE{thm}\isamarkupfalse%
\ hat{\isacharunderscore}{\kern0pt}ord{\isacharunderscore}{\kern0pt}def%
\isanewline%
}%
\SNIP{Hybrids-Paper-Statements:thm:hat-ord-def-1}{%
\isa{\isaconst{hat{\isacharunderscore}{\kern0pt}ord}\ \isavar{sS}\ \isavar{sEq}\ \isavar{sMem}\ \isavar{sAll}\ \isavar{W}\ \isavar{HS}\ \isavar{ent}\ \isavar{sEmp}\ \isavar{sPair}\ \isavar{sUni}\ \isavar{sPow}\ \isavar{sSep}\ \isavar{sRep}\ \isavar{sOmg}\ \isavar{ord}\ {\isasymequiv}\ {\isacharparenleft}{\kern0pt}\isaconst{gml{\isacharunderscore}{\kern0pt}nat}\ \isavar{sS}\ \isavar{sEq}\ \isavar{sMem}\ \isavar{sAll}\ \isavar{W}\ \isavar{HS}\ \isavar{ent}\ \isavar{sEmp}\ \isavar{sPair}\ \isavar{sUni}\ \isavar{sPow}\ \isavar{sSep}\ \isavar{sRep}\ \isavar{sOmg}\ {\isasymand}\ \isaconst{gsetW{\isacharunderscore}{\kern0pt}found}\ \isavar{sS}\ \isavar{sEq}\ \isavar{sMem}\ \isavar{sAll}\ \isavar{W}\ \isavar{HS}\ \isavar{ent}{\isacharparenright}{\kern0pt}\ {\isasymand}\ \isaconst{gcalc{\isacharunderscore}{\kern0pt}sig{\isacharunderscore}{\kern0pt}nind}\ \isavar{W}\ \isavar{HS}\ \isavar{ent}\ {\isasymand}\ \isaconst{hat{\isacharunderscore}{\kern0pt}ord{\isacharunderscore}{\kern0pt}axioms}\ \isavar{sEq}\ \isavar{sMem}\ \isavar{sAll}\ \isavar{W}\ \isavar{ent}\ \isavar{sEmp}\ \isavar{sPair}\ \isavar{sUni}\ \isavar{sPow}\ \isavar{sSep}\ \isavar{sOmg}\ \isavar{ord}}%
}%
\SNIP{Hybrids-Paper-Statements:thm:hat-ord-axioms-def-0}{%
\isakeywordONE{thm}\isamarkupfalse%
\ hat{\isacharunderscore}{\kern0pt}ord{\isacharunderscore}{\kern0pt}axioms{\isacharunderscore}{\kern0pt}def%
\isanewline%
}%
\SNIP{Hybrids-Paper-Statements:thm:hat-ord-axioms-def-1}{%
\isa{\isaconst{hat{\isacharunderscore}{\kern0pt}ord{\isacharunderscore}{\kern0pt}axioms}\ \isavar{sEq}\ \isavar{sMem}\ \isavar{sAll}\ \isavar{W}\ \isavar{ent}\ \isavar{sEmp}\ \isavar{sPair}\ \isavar{sUni}\ \isavar{sPow}\ \isavar{sSep}\ \isavar{sOmg}\ \isavar{ord}\ {\isasymequiv}\ {\isacharparenleft}{\kern0pt}{\isacharparenleft}{\kern0pt}{\isasymforall}\isabound{{\isasymsigma}}\ \isabound{t}{\isachardot}{\kern0pt}\ \isabound{{\isasymsigma}}\ {\isasymdownharpoonleft}\ \isavar{ord}\ \isabound{t}\ {\isacharequal}{\kern0pt}\ \isavar{ord}\ {\isacharparenleft}{\kern0pt}\isabound{{\isasymsigma}}\ {\isasymdownharpoonleft}\ \isabound{t}{\isacharparenright}{\kern0pt}{\isacharparenright}{\kern0pt}\ {\isasymand}\ {\isacharparenleft}{\kern0pt}{\isasymforall}\isabound{t}{\isachardot}{\kern0pt}\ \isavar{W}\ {\isacharparenleft}{\kern0pt}\isavar{ord}\ \isabound{t}{\isacharparenright}{\kern0pt}\ {\isacharequal}{\kern0pt}\ \isavar{W}\ \isabound{t}{\isacharparenright}{\kern0pt}\ {\isasymand}\ {\isacharparenleft}{\kern0pt}{\isasymforall}\isabound{{\isasymGamma}}{\isachardot}{\kern0pt}\ \isaconst{wfcW}\ \isavar{W}\ \isabound{{\isasymGamma}}\ {\isasymlongrightarrow}\ \isavar{ent}\ \isabound{{\isasymGamma}}\ {\isacharparenleft}{\kern0pt}\isavar{sEq}\ {\isacharparenleft}{\kern0pt}\isavar{ord}\ \isaconst{rga{\isachardot}{\kern0pt}trm{\isadigit{0}}}{\isacharparenright}{\kern0pt}\ \isavar{sEmp}{\isacharparenright}{\kern0pt}{\isacharparenright}{\kern0pt}{\isacharparenright}{\kern0pt}\ {\isasymand}\ {\isacharparenleft}{\kern0pt}{\isasymforall}\isabound{{\isasymGamma}}\ \isabound{i}{\isachardot}{\kern0pt}\ \isaconst{wfcW}\ \isavar{W}\ \isabound{{\isasymGamma}}\ {\isasymlongrightarrow}\ \isavar{ent}\ \isabound{{\isasymGamma}}\ {\isacharparenleft}{\kern0pt}\isaconst{rga{\isachardot}{\kern0pt}trmNat}\ \isabound{i}{\isacharparenright}{\kern0pt}\ {\isasymlongrightarrow}\ \isavar{ent}\ \isabound{{\isasymGamma}}\ {\isacharparenleft}{\kern0pt}\isavar{sEq}\ {\isacharparenleft}{\kern0pt}\isavar{ord}\ {\isacharparenleft}{\kern0pt}\isaconst{rga{\isachardot}{\kern0pt}trmSuc}\ \isabound{i}{\isacharparenright}{\kern0pt}{\isacharparenright}{\kern0pt}\ {\isacharparenleft}{\kern0pt}\isaconst{gml{\isacharunderscore}{\kern0pt}pib{\isachardot}{\kern0pt}gml{\isacharunderscore}{\kern0pt}suc}\ \isavar{sPair}\ \isavar{sUni}\ {\isacharparenleft}{\kern0pt}\isavar{ord}\ \isabound{i}{\isacharparenright}{\kern0pt}{\isacharparenright}{\kern0pt}{\isacharparenright}{\kern0pt}{\isacharparenright}{\kern0pt}\ {\isasymand}\ {\isacharparenleft}{\kern0pt}{\isasymforall}\isabound{{\isasymGamma}}\ \isabound{i}{\isachardot}{\kern0pt}\ \isaconst{wfcW}\ \isavar{W}\ \isabound{{\isasymGamma}}\ {\isasymlongrightarrow}\ \isavar{ent}\ \isabound{{\isasymGamma}}\ {\isacharparenleft}{\kern0pt}\isaconst{rga{\isachardot}{\kern0pt}trmNat}\ \isabound{i}{\isacharparenright}{\kern0pt}\ {\isasymlongrightarrow}\ \isavar{ent}\ \isabound{{\isasymGamma}}\ {\isacharparenleft}{\kern0pt}\isavar{sMem}\ {\isacharparenleft}{\kern0pt}\isavar{ord}\ \isabound{i}{\isacharparenright}{\kern0pt}\ {\isacharparenleft}{\kern0pt}\isaconst{gml{\isacharunderscore}{\kern0pt}nat{\isachardot}{\kern0pt}gml{\isacharunderscore}{\kern0pt}N}\ \isavar{sMem}\ \isavar{sAll}\ \isavar{sEmp}\ \isavar{sPair}\ \isavar{sUni}\ \isavar{sPow}\ \isavar{sSep}\ \isavar{sOmg}{\isacharparenright}{\kern0pt}{\isacharparenright}{\kern0pt}{\isacharparenright}{\kern0pt}\ {\isasymand}\ {\isacharparenleft}{\kern0pt}{\isasymforall}\isabound{{\isasymGamma}}\ \isabound{m}\ \isabound{n}{\isachardot}{\kern0pt}\ \isaconst{wfcW}\ \isavar{W}\ \isabound{{\isasymGamma}}\ {\isasymlongrightarrow}\ \isavar{ent}\ \isabound{{\isasymGamma}}\ {\isacharparenleft}{\kern0pt}\isaconst{rga{\isachardot}{\kern0pt}trmNat}\ \isabound{m}{\isacharparenright}{\kern0pt}\ {\isasymlongrightarrow}\ \isavar{ent}\ \isabound{{\isasymGamma}}\ {\isacharparenleft}{\kern0pt}\isaconst{rga{\isachardot}{\kern0pt}trmNat}\ \isabound{n}{\isacharparenright}{\kern0pt}\ {\isasymlongrightarrow}\ \isavar{ent}\ \isabound{{\isasymGamma}}\ {\isacharparenleft}{\kern0pt}\isavar{sEq}\ {\isacharparenleft}{\kern0pt}\isavar{ord}\ \isabound{m}{\isacharparenright}{\kern0pt}\ {\isacharparenleft}{\kern0pt}\isavar{ord}\ \isabound{n}{\isacharparenright}{\kern0pt}{\isacharparenright}{\kern0pt}\ {\isasymlongrightarrow}\ \isavar{ent}\ \isabound{{\isasymGamma}}\ {\isacharparenleft}{\kern0pt}\isaconst{rga{\isachardot}{\kern0pt}trmEq}\ \isabound{m}\ \isabound{n}{\isacharparenright}{\kern0pt}{\isacharparenright}{\kern0pt}}%
}%
\SNIP{Hybrids-Paper-Statements:thm:hat-full-def-0}{%
\isakeywordONE{thm}\isamarkupfalse%
\ hat{\isacharunderscore}{\kern0pt}full{\isacharunderscore}{\kern0pt}def%
\isanewline%
}%
\SNIP{Hybrids-Paper-Statements:thm:hat-full-def-1}{%
\isa{\isaconst{hat{\isacharunderscore}{\kern0pt}full}\ \isavar{sS}\ \isavar{sEq}\ \isavar{sMem}\ \isavar{sAll}\ \isavar{W}\ \isavar{HS}\ \isavar{ent}\ \isavar{sPair}\ \isavar{sUni}\ \isavar{sSep}\ \isavar{sEmp}\ \isavar{sRep}\ \isavar{sPow}\ \isavar{sOmg}\ {\isasymequiv}\ \isaconst{hat{\isacharunderscore}{\kern0pt}kit}\ \isavar{sS}\ \isavar{sEq}\ \isavar{sMem}\ \isavar{sAll}\ \isavar{W}\ \isavar{HS}\ \isavar{ent}\ \isavar{sPair}\ \isavar{sUni}\ \isavar{sSep}\ \isavar{sEmp}\ \isavar{sRep}\ \isavar{sPow}\ \isavar{sOmg}\ {\isasymand}\ \isaconst{gsetW{\isacharunderscore}{\kern0pt}found}\ \isavar{sS}\ \isavar{sEq}\ \isavar{sMem}\ \isavar{sAll}\ \isavar{W}\ \isavar{HS}\ \isavar{ent}}%
}%
\SNIP{Hybrids-Paper-Statements:thm:hat-kit-def-0}{%
\isakeywordONE{thm}\isamarkupfalse%
\ hat{\isacharunderscore}{\kern0pt}kit{\isacharunderscore}{\kern0pt}def%
\isanewline%
}%
\SNIP{Hybrids-Paper-Statements:thm:hat-kit-def-1}{%
\isa{\isaconst{hat{\isacharunderscore}{\kern0pt}kit}\ \isavar{sS}\ \isavar{sEq}\ \isavar{sMem}\ \isavar{sAll}\ \isavar{W}\ \isavar{HS}\ \isavar{ent}\ \isavar{sPair}\ \isavar{sUni}\ \isavar{sSep}\ \isavar{sEmp}\ \isavar{sRep}\ \isavar{sPow}\ \isavar{sOmg}\ {\isasymequiv}\ \isaconst{kur{\isacharunderscore}{\kern0pt}fo}\ \isavar{sS}\ \isavar{sEq}\ \isavar{sMem}\ \isavar{sAll}\ \isavar{W}\ \isavar{HS}\ \isavar{ent}\ \isavar{sPair}\ \isavar{sUni}\ \isavar{sSep}\ \isavar{sEmp}\ \isavar{sRep}\ {\isasymand}\ \isaconst{gml{\isacharunderscore}{\kern0pt}nat}\ \isavar{sS}\ \isavar{sEq}\ \isavar{sMem}\ \isavar{sAll}\ \isavar{W}\ \isavar{HS}\ \isavar{ent}\ \isavar{sEmp}\ \isavar{sPair}\ \isavar{sUni}\ \isavar{sPow}\ \isavar{sSep}\ \isavar{sRep}\ \isavar{sOmg}\ {\isasymand}\ \isaconst{gcalc{\isacharunderscore}{\kern0pt}sig{\isacharunderscore}{\kern0pt}nind}\ \isavar{W}\ \isavar{HS}\ \isavar{ent}}%
}%
\SNIP{Hybrids-Paper-Statements:thm:sri-tab-def+1-0}{%
\isakeywordONE{thm}\isamarkupfalse%
\ sri{\isacharunderscore}{\kern0pt}tab{\isacharunderscore}{\kern0pt}def%
\isanewline%
}%
\SNIP{Hybrids-Paper-Statements:thm:sri-tab-def+1-1}{%
\isa{\isaconst{sri{\isacharunderscore}{\kern0pt}tab}\ \isavar{slt}\ \isavar{sR}\ \isavar{E}\ \isavar{ar}\ \isavar{lv}\ \isavar{ante}\ {\isasymequiv}\ \isaconst{sri{\isacharunderscore}{\kern0pt}ord}\ \isavar{sR}\ {\isasymand}\ \isaconst{sri{\isacharunderscore}{\kern0pt}tab{\isacharunderscore}{\kern0pt}axioms}\ \isavar{slt}\ \isavar{sR}\ \isavar{E}\ \isavar{ar}\ \isavar{lv}\ \isavar{ante}}%
}%
\SNIP{Hybrids-Paper-Statements:thm:sri-tab-axioms-def+1-0}{%
\isakeywordONE{thm}\isamarkupfalse%
\ sri{\isacharunderscore}{\kern0pt}tab{\isacharunderscore}{\kern0pt}axioms{\isacharunderscore}{\kern0pt}def%
\isanewline%
}%
\SNIP{Hybrids-Paper-Statements:thm:sri-tab-axioms-def+1-1}{%
\isa{\isaconst{sri{\isacharunderscore}{\kern0pt}tab{\isacharunderscore}{\kern0pt}axioms}\ \isavar{slt}\ \isavar{sR}\ \isavar{E}\ \isavar{ar}\ \isavar{lv}\ \isavar{ante}\ {\isasymequiv}\ {\isacharparenleft}{\kern0pt}{\isacharparenleft}{\kern0pt}{\isasymforall}\isabound{k}{\isachardot}{\kern0pt}\ \isabound{k}\ {\isasymin}\ \isavar{E}\ {\isasymlongrightarrow}\ {\isadigit{1}}{\isadigit{0}}\ {\isasymle}\ \isabound{k}{\isacharparenright}{\kern0pt}\ {\isasymand}\ {\isacharparenleft}{\kern0pt}{\isasymforall}\isabound{k}\ \isabound{ts}\ \isabound{{\isasymsigma}}{\isachardot}{\kern0pt}\ \isabound{k}\ {\isasymin}\ \isavar{E}\ {\isasymlongrightarrow}\ \isaconst{length}\ \isabound{ts}\ {\isacharequal}{\kern0pt}\ \isavar{ar}\ \isabound{k}\ {\isasymlongrightarrow}\ \isabound{{\isasymsigma}}\ {\isasymdownharpoonleft}\ \isavar{ante}\ \isabound{k}\ \isabound{ts}\ {\isacharequal}{\kern0pt}\ \isavar{ante}\ \isabound{k}\ {\isacharparenleft}{\kern0pt}\isaconst{map}\ {\isacharparenleft}{\kern0pt}{\isacharparenleft}{\kern0pt}{\isasymdownharpoonleft}{\isacharparenright}{\kern0pt}\ \isabound{{\isasymsigma}}{\isacharparenright}{\kern0pt}\ \isabound{ts}{\isacharparenright}{\kern0pt}{\isacharparenright}{\kern0pt}{\isacharparenright}{\kern0pt}\ {\isasymand}\ {\isacharparenleft}{\kern0pt}{\isasymforall}\isabound{k}\ \isabound{ts}{\isachardot}{\kern0pt}\ \isabound{k}\ {\isasymin}\ \isavar{E}\ {\isasymlongrightarrow}\ \isaconst{length}\ \isabound{ts}\ {\isacharequal}{\kern0pt}\ \isavar{ar}\ \isabound{k}\ {\isasymlongrightarrow}\ {\isacharparenleft}{\kern0pt}{\isasymforall}\isabound{t}{\isasymin}\isaconst{set}\ \isabound{ts}{\isachardot}{\kern0pt}\ \isaconst{rga{\isachardot}{\kern0pt}wftx}\ \isavar{E}\ \isabound{t}{\isacharparenright}{\kern0pt}\ {\isasymlongrightarrow}\ \isaconst{rga{\isachardot}{\kern0pt}wftx}\ \isavar{E}\ {\isacharparenleft}{\kern0pt}\isavar{ante}\ \isabound{k}\ \isabound{ts}{\isacharparenright}{\kern0pt}{\isacharparenright}{\kern0pt}\ {\isasymand}\ {\isacharparenleft}{\kern0pt}{\isasymforall}\isabound{k}\ \isabound{ns}{\isachardot}{\kern0pt}\ \isabound{k}\ {\isasymin}\ \isavar{E}\ {\isasymlongrightarrow}\ \isaconst{length}\ \isabound{ns}\ {\isacharequal}{\kern0pt}\ \isavar{ar}\ \isabound{k}\ {\isasymlongrightarrow}\ \isaconst{rga{\isachardot}{\kern0pt}sri{\isacharunderscore}{\kern0pt}gd}\ \isavar{slt}\ \isavar{sR}\ \isavar{E}\ \isavar{lv}\ \isavar{ar}\ {\isacharparenleft}{\kern0pt}\isavar{lv}\ \isabound{k}{\isacharparenright}{\kern0pt}\ {\isacharparenleft}{\kern0pt}if\ {\isadigit{0}}\ {\isacharless}{\kern0pt}\ \isavar{ar}\ \isabound{k}\ then\ \isaconst{hd}\ \isabound{ns}\ else\ {\isadigit{0}}{\isacharparenright}{\kern0pt}\ {\isacharbraceleft}{\kern0pt}{\isacharbraceright}{\kern0pt}\ {\isacharbraceleft}{\kern0pt}{\isacharbraceright}{\kern0pt}\ {\isacharparenleft}{\kern0pt}\isavar{ante}\ \isabound{k}\ {\isacharparenleft}{\kern0pt}\isaconst{map}\ \isaconst{rga{\isachardot}{\kern0pt}trm{\isacharunderscore}{\kern0pt}num}\ \isabound{ns}{\isacharparenright}{\kern0pt}{\isacharparenright}{\kern0pt}{\isacharparenright}{\kern0pt}\ {\isasymand}\ {\isacharparenleft}{\kern0pt}{\isasymforall}\isabound{k}{\isachardot}{\kern0pt}\ \isabound{k}\ {\isasymin}\ \isavar{E}\ {\isasymlongrightarrow}\ {\isadigit{0}}\ {\isacharless}{\kern0pt}\ \isavar{ar}\ \isabound{k}\ {\isasymlongrightarrow}\ \isaconst{wf{\isacharunderscore}{\kern0pt}on}\ \isactrlbold {\isasymnat}\ {\isacharbraceleft}{\kern0pt}{\isacharparenleft}{\kern0pt}\isabound{x}{\isacharcomma}{\kern0pt}\ \isabound{y}{\isacharparenright}{\kern0pt}{\isachardot}{\kern0pt}\ \isavar{slt}\ {\isacharparenleft}{\kern0pt}\isavar{lv}\ \isabound{k}{\isacharparenright}{\kern0pt}\ \isabound{x}\ \isabound{y}{\isacharbraceright}{\kern0pt}\ {\isasymor}\ {\isacharparenleft}{\kern0pt}{\isasymforall}\isabound{ts}{\isachardot}{\kern0pt}\ \isaconst{length}\ \isabound{ts}\ {\isacharequal}{\kern0pt}\ \isavar{ar}\ \isabound{k}\ {\isasymlongrightarrow}\ {\isacharparenleft}{\kern0pt}{\isasymexists}\isabound{{\isasympsi}}{\isachardot}{\kern0pt}\ \isavar{ante}\ \isabound{k}\ \isabound{ts}\ {\isacharequal}{\kern0pt}\ \isaconst{rga{\isachardot}{\kern0pt}trmAnd}\ {\isacharparenleft}{\kern0pt}\isaconst{rga{\isachardot}{\kern0pt}trmApp}\ {\isacharparenleft}{\kern0pt}\isaconst{rga{\isachardot}{\kern0pt}sri{\isacharunderscore}{\kern0pt}acc}\ {\isacharparenleft}{\kern0pt}\isavar{sR}\ {\isacharparenleft}{\kern0pt}\isavar{lv}\ \isabound{k}{\isacharparenright}{\kern0pt}{\isacharparenright}{\kern0pt}{\isacharparenright}{\kern0pt}\ {\isacharparenleft}{\kern0pt}\isaconst{hd}\ \isabound{ts}{\isacharparenright}{\kern0pt}{\isacharparenright}{\kern0pt}\ \isabound{{\isasympsi}}{\isacharparenright}{\kern0pt}{\isacharparenright}{\kern0pt}\ {\isasymor}\ {\isacharparenleft}{\kern0pt}{\isasymforall}\isabound{ns}{\isachardot}{\kern0pt}\ \isaconst{length}\ \isabound{ns}\ {\isacharequal}{\kern0pt}\ \isavar{ar}\ \isabound{k}\ {\isasymlongrightarrow}\ \isaconst{sri{\isacharunderscore}{\kern0pt}ok}\ \isavar{E}\ {\isacharparenleft}{\kern0pt}{\isasymlambda}\isabound{j}{\isachardot}{\kern0pt}\ \isavar{lv}\ \isabound{j}\ {\isacharless}{\kern0pt}\ \isavar{lv}\ \isabound{k}{\isacharparenright}{\kern0pt}\ {\isacharparenleft}{\kern0pt}\isavar{ante}\ \isabound{k}\ {\isacharparenleft}{\kern0pt}\isaconst{map}\ \isaconst{rga{\isachardot}{\kern0pt}trm{\isacharunderscore}{\kern0pt}num}\ \isabound{ns}{\isacharparenright}{\kern0pt}{\isacharparenright}{\kern0pt}{\isacharparenright}{\kern0pt}{\isacharparenright}{\kern0pt}}%
}%
\SNIP{Hybrids-Paper-Statements:thm:gsig-def-0}{%
\isakeywordONE{thm}\isamarkupfalse%
\ gsig{\isacharunderscore}{\kern0pt}def%
\isanewline%
}%
\SNIP{Hybrids-Paper-Statements:thm:gsig-def-1}{%
\isa{\isaconst{gsig}\ \isavar{W}\ \isavar{HS}\ {\isasymequiv}\ {\isacharparenleft}{\kern0pt}{\isacharparenleft}{\kern0pt}{\isacharparenleft}{\kern0pt}{\isacharparenleft}{\kern0pt}{\isasymforall}\isabound{v}{\isachardot}{\kern0pt}\ \isavar{W}\ {\isacharparenleft}{\kern0pt}\isaconst{trmVar}\ \isabound{v}{\isacharparenright}{\kern0pt}{\isacharparenright}{\kern0pt}\ {\isasymand}\ \isavar{W}\ \isaconst{rga{\isachardot}{\kern0pt}trmBot}{\isacharparenright}{\kern0pt}\ {\isasymand}\ \isavar{W}\ \isaconst{rga{\isachardot}{\kern0pt}trm{\isadigit{0}}}\ {\isasymand}\ \isavar{W}\ \isactrlbold R{\isacharparenright}{\kern0pt}\ {\isasymand}\ {\isacharparenleft}{\kern0pt}\isavar{W}\ \isactrlbold A\ {\isasymand}\ {\isacharparenleft}{\kern0pt}{\isasymforall}\isabound{a}{\isachardot}{\kern0pt}\ \isavar{W}\ {\isacharparenleft}{\kern0pt}\isaconst{rga{\isachardot}{\kern0pt}trmSuc}\ \isabound{a}{\isacharparenright}{\kern0pt}\ {\isacharequal}{\kern0pt}\ \isavar{W}\ \isabound{a}{\isacharparenright}{\kern0pt}{\isacharparenright}{\kern0pt}\ {\isasymand}\ {\isacharparenleft}{\kern0pt}{\isasymforall}\isabound{a}\ \isabound{b}{\isachardot}{\kern0pt}\ \isavar{W}\ {\isacharparenleft}{\kern0pt}\isaconst{rga{\isachardot}{\kern0pt}trmEq}\ \isabound{a}\ \isabound{b}{\isacharparenright}{\kern0pt}\ {\isacharequal}{\kern0pt}\ {\isacharparenleft}{\kern0pt}\isavar{W}\ \isabound{a}\ {\isasymand}\ \isavar{W}\ \isabound{b}{\isacharparenright}{\kern0pt}{\isacharparenright}{\kern0pt}\ {\isasymand}\ {\isacharparenleft}{\kern0pt}{\isasymforall}\isabound{a}{\isachardot}{\kern0pt}\ \isavar{W}\ {\isacharparenleft}{\kern0pt}\isaconst{rga{\isachardot}{\kern0pt}trmNeg}\ \isabound{a}{\isacharparenright}{\kern0pt}\ {\isacharequal}{\kern0pt}\ \isavar{W}\ \isabound{a}{\isacharparenright}{\kern0pt}{\isacharparenright}{\kern0pt}\ {\isasymand}\ {\isacharparenleft}{\kern0pt}{\isacharparenleft}{\kern0pt}{\isacharparenleft}{\kern0pt}{\isasymforall}\isabound{a}\ \isabound{b}{\isachardot}{\kern0pt}\ \isavar{W}\ {\isacharparenleft}{\kern0pt}\isaconst{rga{\isachardot}{\kern0pt}trmOr}\ \isabound{a}\ \isabound{b}{\isacharparenright}{\kern0pt}\ {\isacharequal}{\kern0pt}\ {\isacharparenleft}{\kern0pt}\isavar{W}\ \isabound{a}\ {\isasymand}\ \isavar{W}\ \isabound{b}{\isacharparenright}{\kern0pt}{\isacharparenright}{\kern0pt}\ {\isasymand}\ {\isacharparenleft}{\kern0pt}{\isasymforall}\isabound{b}{\isachardot}{\kern0pt}\ \isavar{W}\ {\isacharparenleft}{\kern0pt}\isactrlbold {\isasymlambda}\isabound{b}{\isacharparenright}{\kern0pt}\ {\isacharequal}{\kern0pt}\ \isavar{W}\ \isabound{b}{\isacharparenright}{\kern0pt}{\isacharparenright}{\kern0pt}\ {\isasymand}\ {\isacharparenleft}{\kern0pt}{\isasymforall}\isabound{f}\ \isabound{a}{\isachardot}{\kern0pt}\ \isavar{W}\ {\isacharparenleft}{\kern0pt}\isaconst{rga{\isachardot}{\kern0pt}trmApp}\ \isabound{f}\ \isabound{a}{\isacharparenright}{\kern0pt}\ {\isacharequal}{\kern0pt}\ {\isacharparenleft}{\kern0pt}\isavar{W}\ \isabound{f}\ {\isasymand}\ \isavar{W}\ \isabound{a}{\isacharparenright}{\kern0pt}{\isacharparenright}{\kern0pt}\ {\isasymand}\ {\isacharparenleft}{\kern0pt}{\isasymforall}\isabound{c}\ \isabound{{\isasymsigma}}{\isachardot}{\kern0pt}\ \isavar{W}\ \isabound{c}\ {\isasymlongrightarrow}\ {\isacharparenleft}{\kern0pt}{\isasymforall}\isabound{i}{\isachardot}{\kern0pt}\ \isavar{W}\ {\isacharparenleft}{\kern0pt}\isabound{{\isasymsigma}}\ \isabound{i}{\isacharparenright}{\kern0pt}{\isacharparenright}{\kern0pt}\ {\isasymlongrightarrow}\ \isavar{W}\ {\isacharparenleft}{\kern0pt}\isaconst{trm{\isacharunderscore}{\kern0pt}subf}\ \isabound{{\isasymsigma}}\ \isabound{c}{\isacharparenright}{\kern0pt}{\isacharparenright}{\kern0pt}{\isacharparenright}{\kern0pt}\ {\isasymand}\ {\isacharparenleft}{\kern0pt}{\isacharparenleft}{\kern0pt}{\isasymforall}\isabound{{\isasymsigma}}\ \isabound{c}{\isachardot}{\kern0pt}\ \isavar{W}\ {\isacharparenleft}{\kern0pt}\isaconst{trm{\isacharunderscore}{\kern0pt}subf}\ \isabound{{\isasymsigma}}\ \isabound{c}{\isacharparenright}{\kern0pt}\ {\isasymlongrightarrow}\ \isavar{W}\ \isabound{c}{\isacharparenright}{\kern0pt}\ {\isasymand}\ {\isacharparenleft}{\kern0pt}{\isasymforall}\isabound{c}\ \isabound{c{\isacharprime}{\kern0pt}}{\isachardot}{\kern0pt}\ \isavar{HS}\ \isabound{c}\ \isabound{c{\isacharprime}{\kern0pt}}\ {\isasymlongrightarrow}\ \isavar{W}\ \isabound{c}\ {\isasymlongrightarrow}\ \isavar{W}\ \isabound{c{\isacharprime}{\kern0pt}}{\isacharparenright}{\kern0pt}{\isacharparenright}{\kern0pt}\ {\isasymand}\ {\isacharparenleft}{\kern0pt}{\isasymforall}\isabound{c}\ \isabound{c{\isacharprime}{\kern0pt}}{\isachardot}{\kern0pt}\ \isavar{HS}\ \isabound{c}\ \isabound{c{\isacharprime}{\kern0pt}}\ {\isasymlongrightarrow}\ \isavar{W}\ \isabound{c{\isacharprime}{\kern0pt}}\ {\isasymlongrightarrow}\ \isavar{W}\ \isabound{c}{\isacharparenright}{\kern0pt}\ {\isasymand}\ {\isacharparenleft}{\kern0pt}{\isasymforall}\isabound{c}\ \isabound{c{\isacharprime}{\kern0pt}}{\isachardot}{\kern0pt}\ \isaconst{rga{\isachardot}{\kern0pt}hstep}\ \isabound{c}\ \isabound{c{\isacharprime}{\kern0pt}}\ {\isasymlongrightarrow}\ \isavar{HS}\ \isabound{c}\ \isabound{c{\isacharprime}{\kern0pt}}{\isacharparenright}{\kern0pt}}%
}%
\SNIP{Hybrids-Paper-Statements:thm:sri-tab-lv-def+1-0}{%
\isakeywordONE{thm}\isamarkupfalse%
\ sri{\isacharunderscore}{\kern0pt}tab{\isacharunderscore}{\kern0pt}lv{\isacharunderscore}{\kern0pt}def%
\isanewline%
}%
\SNIP{Hybrids-Paper-Statements:thm:sri-tab-lv-def+1-1}{%
\isa{\isaconst{sri{\isacharunderscore}{\kern0pt}tab{\isacharunderscore}{\kern0pt}lv}\ \isavar{slt}\ \isavar{sR}\ \isavar{E}\ \isavar{ar}\ \isavar{lv}\ \isavar{ante}\ {\isasymequiv}\ \isaconst{sri{\isacharunderscore}{\kern0pt}tab}\ \isavar{slt}\ \isavar{sR}\ \isavar{E}\ \isavar{ar}\ \isavar{lv}\ \isavar{ante}\ {\isasymand}\ \isaconst{sri{\isacharunderscore}{\kern0pt}tab{\isacharunderscore}{\kern0pt}lv{\isacharunderscore}{\kern0pt}axioms}\ \isavar{E}\ \isavar{ar}\ \isavar{lv}\ \isavar{ante}}%
}%
\SNIP{Hybrids-Paper-Statements:thm:sri-tab-lv-axioms-def+1-0}{%
\isakeywordONE{thm}\isamarkupfalse%
\ sri{\isacharunderscore}{\kern0pt}tab{\isacharunderscore}{\kern0pt}lv{\isacharunderscore}{\kern0pt}axioms{\isacharunderscore}{\kern0pt}def%
\isanewline%
}%
\SNIP{Hybrids-Paper-Statements:thm:sri-tab-lv-axioms-def+1-1}{%
\isa{\isaconst{sri{\isacharunderscore}{\kern0pt}tab{\isacharunderscore}{\kern0pt}lv{\isacharunderscore}{\kern0pt}axioms}\ \isavar{E}\ \isavar{ar}\ \isavar{lv}\ \isavar{ante}\ {\isasymequiv}\ {\isasymforall}\isabound{k}\ \isabound{ts}{\isachardot}{\kern0pt}\ \isabound{k}\ {\isasymin}\ \isavar{E}\ {\isasymlongrightarrow}\ \isaconst{length}\ \isabound{ts}\ {\isacharequal}{\kern0pt}\ \isavar{ar}\ \isabound{k}\ {\isasymlongrightarrow}\ {\isacharparenleft}{\kern0pt}{\isasymforall}\isabound{t}{\isasymin}\isaconst{set}\ \isabound{ts}{\isachardot}{\kern0pt}\ \isaconst{sri{\isacharunderscore}{\kern0pt}ok}\ \isavar{E}\ {\isacharparenleft}{\kern0pt}{\isasymlambda}\isabound{j}{\isachardot}{\kern0pt}\ \isavar{lv}\ \isabound{j}\ {\isacharless}{\kern0pt}\ \isavar{lv}\ \isabound{k}{\isacharparenright}{\kern0pt}\ \isabound{t}{\isacharparenright}{\kern0pt}\ {\isasymlongrightarrow}\ \isaconst{sri{\isacharunderscore}{\kern0pt}ok}\ \isavar{E}\ {\isacharparenleft}{\kern0pt}{\isasymlambda}\isabound{j}{\isachardot}{\kern0pt}\ \isavar{lv}\ \isabound{j}\ {\isacharless}{\kern0pt}\ \isavar{lv}\ \isabound{k}{\isacharparenright}{\kern0pt}\ {\isacharparenleft}{\kern0pt}\isavar{ante}\ \isabound{k}\ \isabound{ts}{\isacharparenright}{\kern0pt}}%
}%
\SNIP{Hybrids-Paper-Statements:thm:grk-cod-def-0}{%
\isakeywordONE{thm}\isamarkupfalse%
\ grk{\isacharunderscore}{\kern0pt}cod{\isacharunderscore}{\kern0pt}def%
\isanewline%
}%
\SNIP{Hybrids-Paper-Statements:thm:grk-cod-def-1}{%
\isa{\isaconst{grk{\isacharunderscore}{\kern0pt}cod}\ \isavar{E}\ {\isasymequiv}\ {\isasymforall}\isabound{k}{\isachardot}{\kern0pt}\ \isabound{k}\ {\isasymin}\ \isavar{E}\ {\isasymlongrightarrow}\ {\isadigit{1}}{\isadigit{0}}\ {\isasymle}\ \isabound{k}}%
}%
\SNIP{Hybrids-Paper-Statements:thm:gsem-sound-def-0}{%
\isakeywordONE{thm}\isamarkupfalse%
\ gsem{\isacharunderscore}{\kern0pt}sound{\isacharunderscore}{\kern0pt}def%
\isanewline%
}%
\SNIP{Hybrids-Paper-Statements:thm:gsem-sound-def-1}{%
\isa{\isaconst{gsem{\isacharunderscore}{\kern0pt}sound}\ \isavar{S}\ \isavar{X}\ {\isasymequiv}\ \isaconst{gsem}\ \isavar{S}\ {\isasymand}\ \isaconst{gsem{\isacharunderscore}{\kern0pt}sound{\isacharunderscore}{\kern0pt}axioms}\ \isavar{S}\ \isavar{X}}%
}%
\SNIP{Hybrids-Paper-Statements:thm:gsem-sound-axioms-def-0}{%
\isakeywordONE{thm}\isamarkupfalse%
\ gsem{\isacharunderscore}{\kern0pt}sound{\isacharunderscore}{\kern0pt}axioms{\isacharunderscore}{\kern0pt}def%
\isanewline%
}%
\SNIP{Hybrids-Paper-Statements:thm:gsem-sound-axioms-def-1}{%
\isa{\isaconst{gsem{\isacharunderscore}{\kern0pt}sound{\isacharunderscore}{\kern0pt}axioms}\ \isavar{S}\ \isavar{X}\ {\isasymequiv}\ {\isacharparenleft}{\kern0pt}{\isasymforall}\isabound{P}\ \isabound{H}\ \isabound{c}{\isachardot}{\kern0pt}\ \isavar{S}\ \isabound{P}\ \isabound{H}\ \isabound{c}\ {\isasymlongrightarrow}\ \isaconst{rga{\isachardot}{\kern0pt}derives}\ \isabound{P}\ \isabound{H}\ \isabound{c}\ {\isasymor}\ \isavar{X}\ \isabound{P}\ \isabound{H}\ \isabound{c}{\isacharparenright}{\kern0pt}\ {\isasymand}\ {\isacharparenleft}{\kern0pt}{\isasymforall}\isabound{P}\ \isabound{H}\ \isabound{c}{\isachardot}{\kern0pt}\ \isavar{X}\ \isabound{P}\ \isabound{H}\ \isabound{c}\ {\isasymlongrightarrow}\ \isaconst{prf{\isacharunderscore}{\kern0pt}derives{\isachardot}{\kern0pt}valid}\ \isavar{S}\ \isabound{P}\ {\isasymlongrightarrow}\ {\isacharparenleft}{\kern0pt}{\isasymforall}\isabound{H{\isacharprime}{\kern0pt}}\ \isabound{c{\isacharprime}{\kern0pt}}{\isachardot}{\kern0pt}\ \isabound{P}\ {\isasymC}{\isasymlbrakk}\isabound{H{\isacharprime}{\kern0pt}}\ {\isasymturnstile}\ \isabound{c{\isacharprime}{\kern0pt}}{\isasymrbrakk}\ {\isasymlongrightarrow}\ \isaconst{rga{\isachardot}{\kern0pt}wfc}\ \isabound{H{\isacharprime}{\kern0pt}}\ {\isasymlongrightarrow}\ \isaconst{gsem{\isachardot}{\kern0pt}gowsjt}\ \isavar{S}\ \isabound{H{\isacharprime}{\kern0pt}}\ \isabound{c{\isacharprime}{\kern0pt}}{\isacharparenright}{\kern0pt}\ {\isasymlongrightarrow}\ \isaconst{rga{\isachardot}{\kern0pt}wfc}\ \isabound{H}\ {\isasymlongrightarrow}\ \isaconst{gsem{\isachardot}{\kern0pt}gowsjt}\ \isavar{S}\ \isabound{H}\ \isabound{c}{\isacharparenright}{\kern0pt}}%
}%
\SNIP{Hybrids-Paper-Statements:thm:gsem-def-0}{%
\isakeywordONE{thm}\isamarkupfalse%
\ gsem{\isacharunderscore}{\kern0pt}def%
\isanewline%
}%
\SNIP{Hybrids-Paper-Statements:thm:gsem-def-1}{%
\isa{\isaconst{gsem}\ \isavar{S}\ {\isasymequiv}\ \isaconst{GCalc{\isachardot}{\kern0pt}gstep}\ \isavar{S}}%
}%
\SNIP{Hybrids-Paper-Statements:thm:prf-ga-nat-zero-def-0}{%
\isakeywordONE{thm}\isamarkupfalse%
\ prf{\isacharunderscore}{\kern0pt}ga{\isacharunderscore}{\kern0pt}nat{\isacharunderscore}{\kern0pt}zero{\isacharunderscore}{\kern0pt}def%
\isanewline%
}%
\SNIP{Hybrids-Paper-Statements:thm:prf-ga-nat-zero-def-1}{%
\isa{\isaconst{prf{\isacharunderscore}{\kern0pt}ga{\isacharunderscore}{\kern0pt}nat{\isacharunderscore}{\kern0pt}zero}\ \isavar{derives}\ \isavar{trm{\isadigit{0}}{\isachardot}{\kern0pt}{\isadigit{0}}}\ \isavar{trmNat}\ {\isasymequiv}\ {\isasymforall}\isabound{P}\ \isabound{{\isasymGamma}}{\isachardot}{\kern0pt}\ \isavar{derives}\ \isabound{P}\ \isabound{{\isasymGamma}}\ {\isacharparenleft}{\kern0pt}\isavar{trmNat}\ \isavar{trm{\isadigit{0}}{\isachardot}{\kern0pt}{\isadigit{0}}}{\isacharparenright}{\kern0pt}}%
}%
\SNIP{Hybrids-Paper-Statements:thm:rim-kit-def-0}{%
\isakeywordONE{thm}\isamarkupfalse%
\ rim{\isacharunderscore}{\kern0pt}kit{\isacharunderscore}{\kern0pt}def%
\isanewline%
}%
\SNIP{Hybrids-Paper-Statements:thm:rim-kit-def-1}{%
\isa{\isaconst{rim{\isacharunderscore}{\kern0pt}kit}\ \isavar{W}\ \isavar{HS}\ \isavar{ent}\ {\isasymequiv}\ \isaconst{gcalc{\isacharunderscore}{\kern0pt}sig{\isacharunderscore}{\kern0pt}strip}\ \isavar{W}\ \isavar{HS}\ \isavar{ent}}%
}%
\SNIP{Hybrids-Paper-Statements:thm:sri-hostv0-def-0}{%
\isakeywordONE{thm}\isamarkupfalse%
\ sri{\isacharunderscore}{\kern0pt}hostv{\isadigit{0}}{\isacharunderscore}{\kern0pt}def%
\isanewline%
}%
\SNIP{Hybrids-Paper-Statements:thm:sri-hostv0-def-1}{%
\isa{\isaconst{sri{\isacharunderscore}{\kern0pt}hostv{\isadigit{0}}}\ \isavar{slt}\ \isavar{sR}\ \isavar{E}\ \isavar{ar}\ \isavar{lv}\ \isavar{ante}\ \isavar{X}\ {\isasymequiv}\ \isaconst{sri{\isacharunderscore}{\kern0pt}hostv}\ \isavar{slt}\ \isavar{sR}\ \isavar{E}\ \isavar{ar}\ \isavar{lv}\ \isavar{ante}\ \isavar{X}}%
}%
\SNIP{Hybrids-Paper-Statements:thm:sri-ordv-def+1-0}{%
\isakeywordONE{thm}\isamarkupfalse%
\ sri{\isacharunderscore}{\kern0pt}ordv{\isacharunderscore}{\kern0pt}def%
\isanewline%
}%
\SNIP{Hybrids-Paper-Statements:thm:sri-ordv-def+1-1}{%
\isa{\isaconst{sri{\isacharunderscore}{\kern0pt}ordv}\ \isavar{slt}\ \isavar{sR}\ {\isasymequiv}\ \isaconst{sri{\isacharunderscore}{\kern0pt}ord}\ \isavar{sR}\ {\isasymand}\ \isaconst{sri{\isacharunderscore}{\kern0pt}ordv{\isacharunderscore}{\kern0pt}axioms}\ \isavar{slt}\ \isavar{sR}}%
}%
\SNIP{Hybrids-Paper-Statements:thm:sri-ordv-axioms-def+1-0}{%
\isakeywordONE{thm}\isamarkupfalse%
\ sri{\isacharunderscore}{\kern0pt}ordv{\isacharunderscore}{\kern0pt}axioms{\isacharunderscore}{\kern0pt}def%
\isanewline%
}%
\SNIP{Hybrids-Paper-Statements:thm:sri-ordv-axioms-def+1-1}{%
\isa{\isaconst{sri{\isacharunderscore}{\kern0pt}ordv{\isacharunderscore}{\kern0pt}axioms}\ \isavar{slt}\ \isavar{sR}\ {\isasymequiv}\ {\isacharparenleft}{\kern0pt}{\isacharparenleft}{\kern0pt}{\isasymforall}\isabound{r}\ \isabound{x}{\isachardot}{\kern0pt}\ {\isasymnot}\ \isavar{slt}\ \isabound{r}\ \isabound{x}\ \isabound{x}{\isacharparenright}{\kern0pt}\ {\isasymand}\ {\isacharparenleft}{\kern0pt}{\isasymforall}\isabound{r}\ \isabound{x}\ \isabound{y}\ \isabound{z}{\isachardot}{\kern0pt}\ \isavar{slt}\ \isabound{r}\ \isabound{x}\ \isabound{y}\ {\isasymlongrightarrow}\ \isavar{slt}\ \isabound{r}\ \isabound{y}\ \isabound{z}\ {\isasymlongrightarrow}\ \isavar{slt}\ \isabound{r}\ \isabound{x}\ \isabound{z}{\isacharparenright}{\kern0pt}{\isacharparenright}{\kern0pt}\ {\isasymand}\ {\isacharparenleft}{\kern0pt}{\isasymforall}\isabound{r}\ \isabound{x}\ \isabound{y}\ \isabound{z}{\isachardot}{\kern0pt}\ {\isasymnot}\ \isavar{slt}\ \isabound{r}\ \isabound{x}\ \isabound{y}\ {\isasymlongrightarrow}\ {\isasymnot}\ \isavar{slt}\ \isabound{r}\ \isabound{y}\ \isabound{z}\ {\isasymlongrightarrow}\ {\isasymnot}\ \isavar{slt}\ \isabound{r}\ \isabound{x}\ \isabound{z}{\isacharparenright}{\kern0pt}\ {\isasymand}\ {\isacharparenleft}{\kern0pt}{\isasymforall}\isabound{r}\ \isabound{x}{\isachardot}{\kern0pt}\ {\isasymnot}\ \isavar{slt}\ \isabound{r}\ \isabound{x}\ {\isadigit{0}}{\isacharparenright}{\kern0pt}\ {\isasymand}\ {\isacharparenleft}{\kern0pt}{\isasymforall}\isabound{r}\ \isabound{a}\ \isabound{b}{\isachardot}{\kern0pt}\ {\isasymexists}\isabound{s}{\isachardot}{\kern0pt}\ \isaconst{rga{\isachardot}{\kern0pt}wosr}\ \isabound{s}\ {\isacharparenleft}{\kern0pt}\isaconst{rga{\isachardot}{\kern0pt}trmApp}\ {\isacharparenleft}{\kern0pt}\isaconst{rga{\isachardot}{\kern0pt}trmApp}\ {\isacharparenleft}{\kern0pt}\isavar{sR}\ \isabound{r}{\isacharparenright}{\kern0pt}\ {\isacharparenleft}{\kern0pt}\isaconst{rga{\isachardot}{\kern0pt}trm{\isacharunderscore}{\kern0pt}num}\ \isabound{a}{\isacharparenright}{\kern0pt}{\isacharparenright}{\kern0pt}\ {\isacharparenleft}{\kern0pt}\isaconst{rga{\isachardot}{\kern0pt}trm{\isacharunderscore}{\kern0pt}num}\ \isabound{b}{\isacharparenright}{\kern0pt}{\isacharparenright}{\kern0pt}\ {\isasymlbrace}\isavar{slt}\ \isabound{r}\ \isabound{a}\ \isabound{b}{\isasymrbrace}{\isacharparenright}{\kern0pt}}%
}%
\SNIP{Hybrids-Paper-Statements:thm:rim-host-top-def-0}{%
\isakeywordONE{thm}\isamarkupfalse%
\ rim{\isacharunderscore}{\kern0pt}host{\isacharunderscore}{\kern0pt}top{\isacharunderscore}{\kern0pt}def%
\isanewline%
}%
\SNIP{Hybrids-Paper-Statements:thm:rim-host-top-def-1}{%
\isa{\isaconst{rim{\isacharunderscore}{\kern0pt}host{\isacharunderscore}{\kern0pt}top}\ \isavar{W}\ \isavar{HS}\ \isavar{ent}\ \isavar{imp}\ {\isasymequiv}\ \isaconst{rim{\isacharunderscore}{\kern0pt}kit}\ \isavar{W}\ \isavar{HS}\ \isavar{ent}\ {\isasymand}\ \isaconst{gcalc{\isacharunderscore}{\kern0pt}sig{\isacharunderscore}{\kern0pt}nind}\ \isavar{W}\ \isavar{HS}\ \isavar{ent}\ {\isasymand}\ \isaconst{rim{\isacharunderscore}{\kern0pt}host{\isacharunderscore}{\kern0pt}top{\isacharunderscore}{\kern0pt}axioms}\ \isavar{W}\ \isavar{ent}\ \isavar{imp}}%
}%
\SNIP{Hybrids-Paper-Statements:thm:rim-host-top-axioms-def+1-0}{%
\isakeywordONE{thm}\isamarkupfalse%
\ rim{\isacharunderscore}{\kern0pt}host{\isacharunderscore}{\kern0pt}top{\isacharunderscore}{\kern0pt}axioms{\isacharunderscore}{\kern0pt}def%
\isanewline%
}%
\SNIP{Hybrids-Paper-Statements:thm:rim-host-top-axioms-def+1-1}{%
\isa{\isaconst{rim{\isacharunderscore}{\kern0pt}host{\isacharunderscore}{\kern0pt}top{\isacharunderscore}{\kern0pt}axioms}\ \isavar{W}\ \isavar{ent}\ \isavar{imp}\ {\isasymequiv}\ {\isacharparenleft}{\kern0pt}\isaconst{rga{\isachardot}{\kern0pt}rim{\isacharunderscore}{\kern0pt}impS}\ \isavar{imp}\ {\isasymand}\ {\isacharparenleft}{\kern0pt}{\isasymforall}\isabound{x}\ \isabound{x{\isacharprime}{\kern0pt}}\ \isabound{w}\ \isabound{es}\ \isabound{b}\ \isabound{D}{\isachardot}{\kern0pt}\ \isavar{W}\ \isabound{x}\ {\isasymlongrightarrow}\ \isavar{W}\ \isabound{x{\isacharprime}{\kern0pt}}\ {\isasymlongrightarrow}\ \isavar{W}\ \isabound{w}\ {\isasymlongrightarrow}\ {\isacharparenleft}{\kern0pt}{\isasymforall}\isabound{e}{\isasymin}\isaconst{set}\ \isabound{es}{\isachardot}{\kern0pt}\ \isavar{W}\ \isabound{e}{\isacharparenright}{\kern0pt}\ {\isasymlongrightarrow}\ \isavar{W}\ \isabound{b}\ {\isasymlongrightarrow}\ \isavar{W}\ {\isacharparenleft}{\kern0pt}\isavar{imp}\ \isabound{D}\ \isabound{x}\ \isabound{x{\isacharprime}{\kern0pt}}\ \isabound{w}\ \isabound{es}\ \isabound{b}{\isacharparenright}{\kern0pt}{\isacharparenright}{\kern0pt}{\isacharparenright}{\kern0pt}\ {\isasymand}\ {\isacharparenleft}{\kern0pt}{\isasymforall}\isabound{{\isasymGamma}}\ \isabound{x}\ \isabound{x{\isacharprime}{\kern0pt}}\ \isabound{w}\ \isabound{es}\ \isabound{D}\ \isabound{b}{\isachardot}{\kern0pt}\ \isavar{ent}\ \isabound{{\isasymGamma}}\ {\isacharparenleft}{\kern0pt}\isaconst{rga{\isachardot}{\kern0pt}trmNat}\ \isabound{x}{\isacharparenright}{\kern0pt}\ {\isasymlongrightarrow}\ \isavar{ent}\ \isabound{{\isasymGamma}}\ {\isacharparenleft}{\kern0pt}\isaconst{rga{\isachardot}{\kern0pt}trmNat}\ \isabound{x{\isacharprime}{\kern0pt}}{\isacharparenright}{\kern0pt}\ {\isasymlongrightarrow}\ \isavar{ent}\ \isabound{{\isasymGamma}}\ {\isacharparenleft}{\kern0pt}\isaconst{rga{\isachardot}{\kern0pt}trmNat}\ \isabound{w}{\isacharparenright}{\kern0pt}\ {\isasymlongrightarrow}\ {\isacharparenleft}{\kern0pt}{\isasymforall}\isabound{e}{\isasymin}\isaconst{set}\ \isabound{es}{\isachardot}{\kern0pt}\ \isavar{ent}\ \isabound{{\isasymGamma}}\ {\isacharparenleft}{\kern0pt}\isaconst{rga{\isachardot}{\kern0pt}trmNat}\ \isabound{e}{\isacharparenright}{\kern0pt}{\isacharparenright}{\kern0pt}\ {\isasymlongrightarrow}\ \isavar{ent}\ {\isacharparenleft}{\kern0pt}\isaconst{rga{\isachardot}{\kern0pt}rim{\isacharunderscore}{\kern0pt}hyp}\ \isavar{imp}\ \isabound{D}\ \isaconst{gmsV}\ \isabound{es}\ \isabound{x}\ \isabound{x{\isacharprime}{\kern0pt}}\ \isabound{w}\ {\isasymtriangleright}\ \isabound{{\isasymGamma}}{\isacharparenright}{\kern0pt}\ \isabound{b}\ {\isasymlongrightarrow}\ \isavar{ent}\ \isabound{{\isasymGamma}}\ {\isacharparenleft}{\kern0pt}\isavar{imp}\ \isabound{D}\ \isabound{x}\ \isabound{x{\isacharprime}{\kern0pt}}\ \isabound{w}\ \isabound{es}\ \isabound{b}{\isacharparenright}{\kern0pt}{\isacharparenright}{\kern0pt}\ {\isasymand}\ {\isacharparenleft}{\kern0pt}{\isasymforall}\isabound{{\isasymGamma}}\ \isabound{D}\ \isabound{x}\ \isabound{x{\isacharprime}{\kern0pt}}\ \isabound{w}\ \isabound{es}\ \isabound{b}{\isachardot}{\kern0pt}\ \isavar{ent}\ \isabound{{\isasymGamma}}\ {\isacharparenleft}{\kern0pt}\isavar{imp}\ \isabound{D}\ \isabound{x}\ \isabound{x{\isacharprime}{\kern0pt}}\ \isabound{w}\ \isabound{es}\ \isabound{b}{\isacharparenright}{\kern0pt}\ {\isasymlongrightarrow}\ \isavar{ent}\ \isabound{{\isasymGamma}}\ {\isacharparenleft}{\kern0pt}\isaconst{rga{\isachardot}{\kern0pt}rim{\isacharunderscore}{\kern0pt}hyp}\ \isavar{imp}\ \isabound{D}\ \isaconst{gmsV}\ \isabound{es}\ \isabound{x}\ \isabound{x{\isacharprime}{\kern0pt}}\ \isabound{w}{\isacharparenright}{\kern0pt}\ {\isasymlongrightarrow}\ \isavar{W}\ \isabound{b}\ {\isasymlongrightarrow}\ \isavar{ent}\ \isabound{{\isasymGamma}}\ \isabound{b}{\isacharparenright}{\kern0pt}}%
}%
\SNIP{Hybrids-Paper-Statements:thm:sri-cod-def-0}{%
\isakeywordONE{thm}\isamarkupfalse%
\ sri{\isacharunderscore}{\kern0pt}cod{\isacharunderscore}{\kern0pt}def%
\isanewline%
}%
\SNIP{Hybrids-Paper-Statements:thm:sri-cod-def-1}{%
\isa{\isaconst{sri{\isacharunderscore}{\kern0pt}cod}\ \isavar{E}\ {\isasymequiv}\ {\isasymforall}\isabound{k}{\isachardot}{\kern0pt}\ \isabound{k}\ {\isasymin}\ \isavar{E}\ {\isasymlongrightarrow}\ {\isadigit{1}}{\isadigit{0}}\ {\isasymle}\ \isabound{k}}%
}%
\SNIP{Hybrids-Paper-Statements:thm:ga-false-eq-def-0}{%
\isakeywordONE{thm}\isamarkupfalse%
\ ga{\isacharunderscore}{\kern0pt}false{\isacharunderscore}{\kern0pt}eq{\isacharunderscore}{\kern0pt}def%
\isanewline%
}%
\SNIP{Hybrids-Paper-Statements:thm:ga-false-eq-def-1}{%
\isa{\isaconst{ga{\isacharunderscore}{\kern0pt}false{\isacharunderscore}{\kern0pt}eq}\ \isavar{entails}\ \isavar{trm{\isadigit{0}}{\isachardot}{\kern0pt}{\isadigit{0}}}\ \isavar{trmSuc}\ \isavar{trmEq}\ \isavar{trmNeg}\ {\isasymequiv}\ {\isacharparenleft}{\kern0pt}{\isasymforall}\isabound{{\isasymGamma}}\ \isabound{a}{\isachardot}{\kern0pt}\ \isavar{entails}\ \isabound{{\isasymGamma}}\ {\isacharparenleft}{\kern0pt}\isavar{trmNeg}\ \isabound{a}{\isacharparenright}{\kern0pt}\ {\isasymlongrightarrow}\ \isavar{entails}\ \isabound{{\isasymGamma}}\ {\isacharparenleft}{\kern0pt}\isavar{trmEq}\ \isabound{a}\ {\isacharparenleft}{\kern0pt}\isaconst{trm{\isacharunderscore}{\kern0pt}nat{\isacharunderscore}{\kern0pt}cons{\isachardot}{\kern0pt}trm{\isacharunderscore}{\kern0pt}num}\ \isavar{trm{\isadigit{0}}{\isachardot}{\kern0pt}{\isadigit{0}}}\ \isavar{trmSuc}\ {\isadigit{0}}{\isacharparenright}{\kern0pt}{\isacharparenright}{\kern0pt}{\isacharparenright}{\kern0pt}\ {\isasymand}\ {\isacharparenleft}{\kern0pt}{\isasymforall}\isabound{{\isasymGamma}}\ \isabound{a}{\isachardot}{\kern0pt}\ \isavar{entails}\ \isabound{{\isasymGamma}}\ {\isacharparenleft}{\kern0pt}\isavar{trmEq}\ \isabound{a}\ {\isacharparenleft}{\kern0pt}\isaconst{trm{\isacharunderscore}{\kern0pt}nat{\isacharunderscore}{\kern0pt}cons{\isachardot}{\kern0pt}trm{\isacharunderscore}{\kern0pt}num}\ \isavar{trm{\isadigit{0}}{\isachardot}{\kern0pt}{\isadigit{0}}}\ \isavar{trmSuc}\ {\isadigit{0}}{\isacharparenright}{\kern0pt}{\isacharparenright}{\kern0pt}\ {\isasymlongrightarrow}\ \isavar{entails}\ \isabound{{\isasymGamma}}\ {\isacharparenleft}{\kern0pt}\isavar{trmNeg}\ \isabound{a}{\isacharparenright}{\kern0pt}{\isacharparenright}{\kern0pt}}%
}%
\SNIP{Hybrids-Paper-Statements:thm:gcalc-sig-def-0}{%
\isakeywordONE{thm}\isamarkupfalse%
\ gcalc{\isacharunderscore}{\kern0pt}sig{\isacharunderscore}{\kern0pt}def%
\isanewline%
}%
\SNIP{Hybrids-Paper-Statements:thm:gcalc-sig-def-1}{%
\isa{\isaconst{gcalc{\isacharunderscore}{\kern0pt}sig}\ \isavar{W}\ \isavar{HS}\ \isavar{ent}\ {\isasymequiv}\ \isaconst{gsig}\ \isavar{W}\ \isavar{HS}\ {\isasymand}\ \isaconst{gcalc{\isacharunderscore}{\kern0pt}sig{\isacharunderscore}{\kern0pt}axioms}\ \isavar{W}\ \isavar{HS}\ \isavar{ent}}%
}%
\SNIP{Hybrids-Paper-Statements:thm:gcalc-sig-axioms-def-0}{%
\isakeywordONE{thm}\isamarkupfalse%
\ gcalc{\isacharunderscore}{\kern0pt}sig{\isacharunderscore}{\kern0pt}axioms{\isacharunderscore}{\kern0pt}def%
\isanewline%
}%
\SNIP{Hybrids-Paper-Statements:thm:gcalc-sig-axioms-def-1}{%
\isa{\isaconst{gcalc{\isacharunderscore}{\kern0pt}sig{\isacharunderscore}{\kern0pt}axioms}\ \isavar{W}\ \isavar{HS}\ \isavar{ent}\ {\isasymequiv}\ {\isacharparenleft}{\kern0pt}{\isacharparenleft}{\kern0pt}{\isacharparenleft}{\kern0pt}{\isacharparenleft}{\kern0pt}{\isacharparenleft}{\kern0pt}{\isasymforall}\isabound{{\isasymGamma}}\ \isabound{c}{\isachardot}{\kern0pt}\ \isavar{ent}\ \isabound{{\isasymGamma}}\ \isabound{c}\ {\isasymlongrightarrow}\ \isavar{W}\ \isabound{c}{\isacharparenright}{\kern0pt}\ {\isasymand}\ {\isacharparenleft}{\kern0pt}{\isasymforall}\isabound{{\isasymGamma}}\ \isabound{c}\ \isabound{s}\ \isabound{v}{\isachardot}{\kern0pt}\ \isavar{ent}\ \isabound{{\isasymGamma}}\ \isabound{c}\ {\isasymlongrightarrow}\ \isaconst{wfcW}\ \isavar{W}\ \isabound{{\isasymGamma}}\ {\isasymlongrightarrow}\ \isavar{W}\ \isabound{s}\ {\isasymlongrightarrow}\ \isavar{ent}\ {\isacharparenleft}{\kern0pt}{\isacharbrackleft}{\kern0pt}\isabound{v}{\isasymZpinj}\isabound{s}{\isacharbrackright}{\kern0pt}\isabound{{\isasymGamma}}{\isacharparenright}{\kern0pt}\ {\isacharparenleft}{\kern0pt}{\isacharbrackleft}{\kern0pt}\isabound{v}{\isasymZpinj}\isabound{s}{\isacharbrackright}{\kern0pt}\isabound{c}{\isacharparenright}{\kern0pt}{\isacharparenright}{\kern0pt}{\isacharparenright}{\kern0pt}\ {\isasymand}\ {\isacharparenleft}{\kern0pt}{\isasymforall}\isabound{c}\ \isabound{{\isasymGamma}}{\isachardot}{\kern0pt}\ \isavar{W}\ \isabound{c}\ {\isasymlongrightarrow}\ \isavar{ent}\ {\isacharparenleft}{\kern0pt}\isabound{c}\ {\isasymtriangleright}\ \isabound{{\isasymGamma}}{\isacharparenright}{\kern0pt}\ \isabound{c}{\isacharparenright}{\kern0pt}\ {\isasymand}\ {\isacharparenleft}{\kern0pt}{\isasymforall}\isabound{{\isasymGamma}}\ \isabound{c}\ \isabound{a}{\isachardot}{\kern0pt}\ \isavar{ent}\ \isabound{{\isasymGamma}}\ \isabound{c}\ {\isasymlongrightarrow}\ \isavar{ent}\ {\isacharparenleft}{\kern0pt}\isabound{a}\ {\isasymtriangleright}\ \isabound{{\isasymGamma}}{\isacharparenright}{\kern0pt}\ \isabound{c}{\isacharparenright}{\kern0pt}\ {\isasymand}\ {\isacharparenleft}{\kern0pt}{\isasymforall}\isabound{{\isasymGamma}}\ \isabound{a}\ \isabound{c}{\isachardot}{\kern0pt}\ \isavar{ent}\ \isabound{{\isasymGamma}}\ \isabound{a}\ {\isasymlongrightarrow}\ \isavar{ent}\ {\isacharparenleft}{\kern0pt}\isabound{a}\ {\isasymtriangleright}\ \isabound{{\isasymGamma}}{\isacharparenright}{\kern0pt}\ \isabound{c}\ {\isasymlongrightarrow}\ \isavar{ent}\ \isabound{{\isasymGamma}}\ \isabound{c}{\isacharparenright}{\kern0pt}{\isacharparenright}{\kern0pt}\ {\isasymand}\ {\isacharparenleft}{\kern0pt}{\isacharparenleft}{\kern0pt}{\isasymforall}\isabound{{\isasymGamma}}\ \isabound{a}{\isachardot}{\kern0pt}\ \isavar{ent}\ \isabound{{\isasymGamma}}\ \isabound{a}\ {\isasymlongrightarrow}\ \isavar{ent}\ \isabound{{\isasymGamma}}\ {\isacharparenleft}{\kern0pt}\isaconst{rga{\isachardot}{\kern0pt}trmEq}\ \isabound{a}\ {\isacharparenleft}{\kern0pt}\isaconst{rga{\isachardot}{\kern0pt}trm{\isacharunderscore}{\kern0pt}num}\ {\isadigit{1}}{\isacharparenright}{\kern0pt}{\isacharparenright}{\kern0pt}{\isacharparenright}{\kern0pt}\ {\isasymand}\ {\isacharparenleft}{\kern0pt}{\isasymforall}\isabound{{\isasymGamma}}\ \isabound{a}{\isachardot}{\kern0pt}\ \isavar{ent}\ \isabound{{\isasymGamma}}\ {\isacharparenleft}{\kern0pt}\isaconst{rga{\isachardot}{\kern0pt}trmEq}\ \isabound{a}\ {\isacharparenleft}{\kern0pt}\isaconst{rga{\isachardot}{\kern0pt}trm{\isacharunderscore}{\kern0pt}num}\ {\isadigit{1}}{\isacharparenright}{\kern0pt}{\isacharparenright}{\kern0pt}\ {\isasymlongrightarrow}\ \isavar{ent}\ \isabound{{\isasymGamma}}\ \isabound{a}{\isacharparenright}{\kern0pt}{\isacharparenright}{\kern0pt}\ {\isasymand}\ {\isacharparenleft}{\kern0pt}{\isasymforall}\isabound{{\isasymGamma}}\ \isabound{a}{\isachardot}{\kern0pt}\ \isavar{ent}\ \isabound{{\isasymGamma}}\ {\isacharparenleft}{\kern0pt}\isaconst{rga{\isachardot}{\kern0pt}trmNeg}\ \isabound{a}{\isacharparenright}{\kern0pt}\ {\isasymlongrightarrow}\ \isavar{ent}\ \isabound{{\isasymGamma}}\ {\isacharparenleft}{\kern0pt}\isaconst{rga{\isachardot}{\kern0pt}trmEq}\ \isabound{a}\ {\isacharparenleft}{\kern0pt}\isaconst{rga{\isachardot}{\kern0pt}trm{\isacharunderscore}{\kern0pt}num}\ {\isadigit{0}}{\isacharparenright}{\kern0pt}{\isacharparenright}{\kern0pt}{\isacharparenright}{\kern0pt}\ {\isasymand}\ {\isacharparenleft}{\kern0pt}{\isasymforall}\isabound{{\isasymGamma}}\ \isabound{a}{\isachardot}{\kern0pt}\ \isavar{ent}\ \isabound{{\isasymGamma}}\ {\isacharparenleft}{\kern0pt}\isaconst{rga{\isachardot}{\kern0pt}trmEq}\ \isabound{a}\ {\isacharparenleft}{\kern0pt}\isaconst{rga{\isachardot}{\kern0pt}trm{\isacharunderscore}{\kern0pt}num}\ {\isadigit{0}}{\isacharparenright}{\kern0pt}{\isacharparenright}{\kern0pt}\ {\isasymlongrightarrow}\ \isavar{ent}\ \isabound{{\isasymGamma}}\ {\isacharparenleft}{\kern0pt}\isaconst{rga{\isachardot}{\kern0pt}trmNeg}\ \isabound{a}{\isacharparenright}{\kern0pt}{\isacharparenright}{\kern0pt}\ {\isasymand}\ {\isacharparenleft}{\kern0pt}{\isasymforall}\isabound{{\isasymGamma}}\ \isabound{a}\ \isabound{c}{\isachardot}{\kern0pt}\ \isavar{ent}\ \isabound{{\isasymGamma}}\ {\isacharparenleft}{\kern0pt}\isaconst{rga{\isachardot}{\kern0pt}trmNeg}\ \isabound{a}{\isacharparenright}{\kern0pt}\ {\isasymlongrightarrow}\ \isavar{ent}\ \isabound{{\isasymGamma}}\ \isabound{a}\ {\isasymlongrightarrow}\ \isavar{W}\ \isabound{c}\ {\isasymlongrightarrow}\ \isavar{ent}\ \isabound{{\isasymGamma}}\ \isabound{c}{\isacharparenright}{\kern0pt}{\isacharparenright}{\kern0pt}\ {\isasymand}\ {\isacharparenleft}{\kern0pt}{\isacharparenleft}{\kern0pt}{\isacharparenleft}{\kern0pt}{\isasymforall}\isabound{{\isasymGamma}}\ \isabound{a}{\isachardot}{\kern0pt}\ \isavar{ent}\ \isabound{{\isasymGamma}}\ \isabound{a}\ {\isasymlongrightarrow}\ \isavar{ent}\ \isabound{{\isasymGamma}}\ {\isacharparenleft}{\kern0pt}\isaconst{rga{\isachardot}{\kern0pt}trmNeg}\ {\isacharparenleft}{\kern0pt}\isaconst{rga{\isachardot}{\kern0pt}trmNeg}\ \isabound{a}{\isacharparenright}{\kern0pt}{\isacharparenright}{\kern0pt}{\isacharparenright}{\kern0pt}\ {\isasymand}\ {\isacharparenleft}{\kern0pt}{\isasymforall}\isabound{{\isasymGamma}}\ \isabound{a}{\isachardot}{\kern0pt}\ \isavar{ent}\ \isabound{{\isasymGamma}}\ {\isacharparenleft}{\kern0pt}\isaconst{rga{\isachardot}{\kern0pt}trmNeg}\ {\isacharparenleft}{\kern0pt}\isaconst{rga{\isachardot}{\kern0pt}trmNeg}\ \isabound{a}{\isacharparenright}{\kern0pt}{\isacharparenright}{\kern0pt}\ {\isasymlongrightarrow}\ \isavar{ent}\ \isabound{{\isasymGamma}}\ \isabound{a}{\isacharparenright}{\kern0pt}{\isacharparenright}{\kern0pt}\ {\isasymand}\ {\isacharparenleft}{\kern0pt}{\isasymforall}\isabound{{\isasymGamma}}\ \isabound{a}\ \isabound{b}{\isachardot}{\kern0pt}\ \isavar{ent}\ \isabound{{\isasymGamma}}\ \isabound{a}\ {\isasymlongrightarrow}\ \isavar{W}\ \isabound{b}\ {\isasymlongrightarrow}\ \isavar{ent}\ \isabound{{\isasymGamma}}\ {\isacharparenleft}{\kern0pt}\isaconst{rga{\isachardot}{\kern0pt}trmOr}\ \isabound{a}\ \isabound{b}{\isacharparenright}{\kern0pt}{\isacharparenright}{\kern0pt}\ {\isasymand}\ {\isacharparenleft}{\kern0pt}{\isasymforall}\isabound{{\isasymGamma}}\ \isabound{b}\ \isabound{a}{\isachardot}{\kern0pt}\ \isavar{ent}\ \isabound{{\isasymGamma}}\ \isabound{b}\ {\isasymlongrightarrow}\ \isavar{W}\ \isabound{a}\ {\isasymlongrightarrow}\ \isavar{ent}\ \isabound{{\isasymGamma}}\ {\isacharparenleft}{\kern0pt}\isaconst{rga{\isachardot}{\kern0pt}trmOr}\ \isabound{a}\ \isabound{b}{\isacharparenright}{\kern0pt}{\isacharparenright}{\kern0pt}\ {\isasymand}\ {\isacharparenleft}{\kern0pt}{\isasymforall}\isabound{{\isasymGamma}}\ \isabound{a}\ \isabound{b}{\isachardot}{\kern0pt}\ \isavar{ent}\ \isabound{{\isasymGamma}}\ {\isacharparenleft}{\kern0pt}\isaconst{rga{\isachardot}{\kern0pt}trmNeg}\ \isabound{a}{\isacharparenright}{\kern0pt}\ {\isasymlongrightarrow}\ \isavar{ent}\ \isabound{{\isasymGamma}}\ {\isacharparenleft}{\kern0pt}\isaconst{rga{\isachardot}{\kern0pt}trmNeg}\ \isabound{b}{\isacharparenright}{\kern0pt}\ {\isasymlongrightarrow}\ \isavar{ent}\ \isabound{{\isasymGamma}}\ {\isacharparenleft}{\kern0pt}\isaconst{rga{\isachardot}{\kern0pt}trmNeg}\ {\isacharparenleft}{\kern0pt}\isaconst{rga{\isachardot}{\kern0pt}trmOr}\ \isabound{a}\ \isabound{b}{\isacharparenright}{\kern0pt}{\isacharparenright}{\kern0pt}{\isacharparenright}{\kern0pt}{\isacharparenright}{\kern0pt}\ {\isasymand}\ {\isacharparenleft}{\kern0pt}{\isacharparenleft}{\kern0pt}{\isasymforall}\isabound{{\isasymGamma}}\ \isabound{a}\ \isabound{b}\ \isabound{c}{\isachardot}{\kern0pt}\ \isavar{ent}\ \isabound{{\isasymGamma}}\ {\isacharparenleft}{\kern0pt}\isaconst{rga{\isachardot}{\kern0pt}trmOr}\ \isabound{a}\ \isabound{b}{\isacharparenright}{\kern0pt}\ {\isasymlongrightarrow}\ \isavar{ent}\ {\isacharparenleft}{\kern0pt}\isabound{a}\ {\isasymtriangleright}\ \isabound{{\isasymGamma}}{\isacharparenright}{\kern0pt}\ \isabound{c}\ {\isasymlongrightarrow}\ \isavar{ent}\ {\isacharparenleft}{\kern0pt}\isabound{b}\ {\isasymtriangleright}\ \isabound{{\isasymGamma}}{\isacharparenright}{\kern0pt}\ \isabound{c}\ {\isasymlongrightarrow}\ \isavar{ent}\ \isabound{{\isasymGamma}}\ \isabound{c}{\isacharparenright}{\kern0pt}\ {\isasymand}\ {\isacharparenleft}{\kern0pt}{\isasymforall}\isabound{{\isasymGamma}}\ \isabound{a}\ \isabound{b}{\isachardot}{\kern0pt}\ \isavar{ent}\ \isabound{{\isasymGamma}}\ {\isacharparenleft}{\kern0pt}\isaconst{rga{\isachardot}{\kern0pt}trmNeg}\ {\isacharparenleft}{\kern0pt}\isaconst{rga{\isachardot}{\kern0pt}trmOr}\ \isabound{a}\ \isabound{b}{\isacharparenright}{\kern0pt}{\isacharparenright}{\kern0pt}\ {\isasymlongrightarrow}\ \isavar{ent}\ \isabound{{\isasymGamma}}\ {\isacharparenleft}{\kern0pt}\isaconst{rga{\isachardot}{\kern0pt}trmNeg}\ \isabound{a}{\isacharparenright}{\kern0pt}{\isacharparenright}{\kern0pt}\ {\isasymand}\ {\isacharparenleft}{\kern0pt}{\isasymforall}\isabound{{\isasymGamma}}\ \isabound{a}\ \isabound{b}{\isachardot}{\kern0pt}\ \isavar{ent}\ \isabound{{\isasymGamma}}\ {\isacharparenleft}{\kern0pt}\isaconst{rga{\isachardot}{\kern0pt}trmNeg}\ {\isacharparenleft}{\kern0pt}\isaconst{rga{\isachardot}{\kern0pt}trmOr}\ \isabound{a}\ \isabound{b}{\isacharparenright}{\kern0pt}{\isacharparenright}{\kern0pt}\ {\isasymlongrightarrow}\ \isavar{ent}\ \isabound{{\isasymGamma}}\ {\isacharparenleft}{\kern0pt}\isaconst{rga{\isachardot}{\kern0pt}trmNeg}\ \isabound{b}{\isacharparenright}{\kern0pt}{\isacharparenright}{\kern0pt}{\isacharparenright}{\kern0pt}\ {\isasymand}\ {\isacharparenleft}{\kern0pt}{\isasymforall}\isabound{{\isasymGamma}}\ \isabound{a}{\isachardot}{\kern0pt}\ \isavar{ent}\ \isabound{{\isasymGamma}}\ {\isacharparenleft}{\kern0pt}\isaconst{rga{\isachardot}{\kern0pt}trmNat}\ \isabound{a}{\isacharparenright}{\kern0pt}\ {\isasymlongrightarrow}\ \isavar{ent}\ \isabound{{\isasymGamma}}\ {\isacharparenleft}{\kern0pt}\isaconst{rga{\isachardot}{\kern0pt}trmEq}\ \isabound{a}\ \isabound{a}{\isacharparenright}{\kern0pt}{\isacharparenright}{\kern0pt}\ {\isasymand}\ {\isacharparenleft}{\kern0pt}{\isasymforall}\isabound{{\isasymGamma}}\ \isabound{a}{\isachardot}{\kern0pt}\ \isavar{ent}\ \isabound{{\isasymGamma}}\ {\isacharparenleft}{\kern0pt}\isaconst{rga{\isachardot}{\kern0pt}trmEq}\ \isabound{a}\ \isabound{a}{\isacharparenright}{\kern0pt}\ {\isasymlongrightarrow}\ \isavar{ent}\ \isabound{{\isasymGamma}}\ {\isacharparenleft}{\kern0pt}\isaconst{rga{\isachardot}{\kern0pt}trmNat}\ \isabound{a}{\isacharparenright}{\kern0pt}{\isacharparenright}{\kern0pt}\ {\isasymand}\ {\isacharparenleft}{\kern0pt}{\isasymforall}\isabound{{\isasymGamma}}\ \isabound{a}\ \isabound{b}{\isachardot}{\kern0pt}\ \isavar{ent}\ \isabound{{\isasymGamma}}\ {\isacharparenleft}{\kern0pt}\isaconst{rga{\isachardot}{\kern0pt}trmEq}\ \isabound{a}\ \isabound{b}{\isacharparenright}{\kern0pt}\ {\isasymlongrightarrow}\ \isavar{ent}\ \isabound{{\isasymGamma}}\ {\isacharparenleft}{\kern0pt}\isaconst{rga{\isachardot}{\kern0pt}trmEq}\ \isabound{b}\ \isabound{a}{\isacharparenright}{\kern0pt}{\isacharparenright}{\kern0pt}{\isacharparenright}{\kern0pt}\ {\isasymand}\ {\isacharparenleft}{\kern0pt}{\isacharparenleft}{\kern0pt}{\isacharparenleft}{\kern0pt}{\isacharparenleft}{\kern0pt}{\isasymforall}\isabound{{\isasymGamma}}\ \isabound{a}\ \isabound{b}\ \isabound{i}\ \isabound{p}{\isachardot}{\kern0pt}\ \isavar{ent}\ \isabound{{\isasymGamma}}\ {\isacharparenleft}{\kern0pt}\isaconst{rga{\isachardot}{\kern0pt}trmEq}\ \isabound{a}\ \isabound{b}{\isacharparenright}{\kern0pt}\ {\isasymlongrightarrow}\ \isavar{ent}\ \isabound{{\isasymGamma}}\ {\isacharparenleft}{\kern0pt}{\isacharbrackleft}{\kern0pt}\isabound{i}{\isasymZpinj}\isabound{a}{\isacharbrackright}{\kern0pt}\isabound{p}{\isacharparenright}{\kern0pt}\ {\isasymlongrightarrow}\ \isavar{W}\ \isabound{p}\ {\isasymlongrightarrow}\ \isavar{ent}\ \isabound{{\isasymGamma}}\ {\isacharparenleft}{\kern0pt}{\isacharbrackleft}{\kern0pt}\isabound{i}{\isasymZpinj}\isabound{b}{\isacharbrackright}{\kern0pt}\isabound{p}{\isacharparenright}{\kern0pt}{\isacharparenright}{\kern0pt}\ {\isasymand}\ {\isacharparenleft}{\kern0pt}{\isasymforall}\isabound{{\isasymGamma}}\ \isabound{a}\ \isabound{b}{\isachardot}{\kern0pt}\ \isavar{ent}\ \isabound{{\isasymGamma}}\ {\isacharparenleft}{\kern0pt}\isaconst{rga{\isachardot}{\kern0pt}trmNe}\ \isabound{a}\ \isabound{b}{\isacharparenright}{\kern0pt}\ {\isasymlongrightarrow}\ \isavar{ent}\ \isabound{{\isasymGamma}}\ {\isacharparenleft}{\kern0pt}\isaconst{rga{\isachardot}{\kern0pt}trmNe}\ \isabound{b}\ \isabound{a}{\isacharparenright}{\kern0pt}{\isacharparenright}{\kern0pt}{\isacharparenright}{\kern0pt}\ {\isasymand}\ {\isacharparenleft}{\kern0pt}{\isasymforall}\isabound{{\isasymGamma}}\ \isabound{a}\ \isabound{b}{\isachardot}{\kern0pt}\ \isavar{ent}\ \isabound{{\isasymGamma}}\ {\isacharparenleft}{\kern0pt}\isaconst{rga{\isachardot}{\kern0pt}trmNat}\ \isabound{a}{\isacharparenright}{\kern0pt}\ {\isasymlongrightarrow}\ \isavar{ent}\ \isabound{{\isasymGamma}}\ {\isacharparenleft}{\kern0pt}\isaconst{rga{\isachardot}{\kern0pt}trmNat}\ \isabound{b}{\isacharparenright}{\kern0pt}\ {\isasymlongrightarrow}\ \isavar{ent}\ \isabound{{\isasymGamma}}\ {\isacharparenleft}{\kern0pt}\isaconst{rga{\isachardot}{\kern0pt}trmTypeBool}\ {\isacharparenleft}{\kern0pt}\isaconst{rga{\isachardot}{\kern0pt}trmEq}\ \isabound{a}\ \isabound{b}{\isacharparenright}{\kern0pt}{\isacharparenright}{\kern0pt}{\isacharparenright}{\kern0pt}\ {\isasymand}\ {\isacharparenleft}{\kern0pt}{\isasymforall}\isabound{{\isasymGamma}}\ \isabound{a}\ \isabound{b}{\isachardot}{\kern0pt}\ \isavar{ent}\ \isabound{{\isasymGamma}}\ {\isacharparenleft}{\kern0pt}\isaconst{rga{\isachardot}{\kern0pt}trmTypeBool}\ {\isacharparenleft}{\kern0pt}\isaconst{rga{\isachardot}{\kern0pt}trmEq}\ \isabound{a}\ \isabound{b}{\isacharparenright}{\kern0pt}{\isacharparenright}{\kern0pt}\ {\isasymlongrightarrow}\ \isavar{ent}\ \isabound{{\isasymGamma}}\ {\isacharparenleft}{\kern0pt}\isaconst{rga{\isachardot}{\kern0pt}trmAnd}\ {\isacharparenleft}{\kern0pt}\isaconst{rga{\isachardot}{\kern0pt}trmNat}\ \isabound{a}{\isacharparenright}{\kern0pt}\ {\isacharparenleft}{\kern0pt}\isaconst{rga{\isachardot}{\kern0pt}trmNat}\ \isabound{b}{\isacharparenright}{\kern0pt}{\isacharparenright}{\kern0pt}{\isacharparenright}{\kern0pt}\ {\isasymand}\ {\isacharparenleft}{\kern0pt}{\isasymforall}\isabound{{\isasymGamma}}{\isachardot}{\kern0pt}\ \isavar{ent}\ \isabound{{\isasymGamma}}\ {\isacharparenleft}{\kern0pt}\isaconst{rga{\isachardot}{\kern0pt}trmNat}\ \isaconst{rga{\isachardot}{\kern0pt}trm{\isadigit{0}}}{\isacharparenright}{\kern0pt}{\isacharparenright}{\kern0pt}{\isacharparenright}{\kern0pt}\ {\isasymand}\ {\isacharparenleft}{\kern0pt}{\isacharparenleft}{\kern0pt}{\isasymforall}\isabound{{\isasymGamma}}\ \isabound{a}{\isachardot}{\kern0pt}\ \isavar{ent}\ \isabound{{\isasymGamma}}\ {\isacharparenleft}{\kern0pt}\isaconst{rga{\isachardot}{\kern0pt}trmNat}\ \isabound{a}{\isacharparenright}{\kern0pt}\ {\isasymlongrightarrow}\ \isavar{ent}\ \isabound{{\isasymGamma}}\ {\isacharparenleft}{\kern0pt}\isaconst{rga{\isachardot}{\kern0pt}trmNe}\ {\isacharparenleft}{\kern0pt}\isaconst{rga{\isachardot}{\kern0pt}trmSuc}\ \isabound{a}{\isacharparenright}{\kern0pt}\ \isaconst{rga{\isachardot}{\kern0pt}trm{\isadigit{0}}}{\isacharparenright}{\kern0pt}{\isacharparenright}{\kern0pt}\ {\isasymand}\ {\isacharparenleft}{\kern0pt}{\isasymforall}\isabound{{\isasymGamma}}\ \isabound{a}\ \isabound{b}{\isachardot}{\kern0pt}\ \isavar{ent}\ \isabound{{\isasymGamma}}\ {\isacharparenleft}{\kern0pt}\isaconst{rga{\isachardot}{\kern0pt}trmNe}\ \isabound{a}\ \isabound{b}{\isacharparenright}{\kern0pt}\ {\isasymlongrightarrow}\ \isavar{ent}\ \isabound{{\isasymGamma}}\ {\isacharparenleft}{\kern0pt}\isaconst{rga{\isachardot}{\kern0pt}trmNe}\ {\isacharparenleft}{\kern0pt}\isaconst{rga{\isachardot}{\kern0pt}trmSuc}\ \isabound{a}{\isacharparenright}{\kern0pt}\ {\isacharparenleft}{\kern0pt}\isaconst{rga{\isachardot}{\kern0pt}trmSuc}\ \isabound{b}{\isacharparenright}{\kern0pt}{\isacharparenright}{\kern0pt}{\isacharparenright}{\kern0pt}\ {\isasymand}\ {\isacharparenleft}{\kern0pt}{\isasymforall}\isabound{{\isasymGamma}}\ \isabound{a}{\isachardot}{\kern0pt}\ \isavar{ent}\ \isabound{{\isasymGamma}}\ {\isacharparenleft}{\kern0pt}\isaconst{rga{\isachardot}{\kern0pt}trmNat}\ \isabound{a}{\isacharparenright}{\kern0pt}\ {\isasymlongrightarrow}\ \isavar{ent}\ \isabound{{\isasymGamma}}\ {\isacharparenleft}{\kern0pt}\isaconst{rga{\isachardot}{\kern0pt}trmNat}\ {\isacharparenleft}{\kern0pt}\isaconst{rga{\isachardot}{\kern0pt}trmSuc}\ \isabound{a}{\isacharparenright}{\kern0pt}{\isacharparenright}{\kern0pt}{\isacharparenright}{\kern0pt}{\isacharparenright}{\kern0pt}\ {\isasymand}\ {\isacharparenleft}{\kern0pt}{\isasymforall}\isabound{{\isasymGamma}}\ \isabound{a}\ \isabound{b}{\isachardot}{\kern0pt}\ \isavar{ent}\ \isabound{{\isasymGamma}}\ {\isacharparenleft}{\kern0pt}\isaconst{rga{\isachardot}{\kern0pt}trmEq}\ {\isacharparenleft}{\kern0pt}\isaconst{rga{\isachardot}{\kern0pt}trmSuc}\ \isabound{a}{\isacharparenright}{\kern0pt}\ {\isacharparenleft}{\kern0pt}\isaconst{rga{\isachardot}{\kern0pt}trmSuc}\ \isabound{b}{\isacharparenright}{\kern0pt}{\isacharparenright}{\kern0pt}\ {\isasymlongrightarrow}\ \isavar{ent}\ \isabound{{\isasymGamma}}\ {\isacharparenleft}{\kern0pt}\isaconst{rga{\isachardot}{\kern0pt}trmEq}\ \isabound{a}\ \isabound{b}{\isacharparenright}{\kern0pt}{\isacharparenright}{\kern0pt}\ {\isasymand}\ {\isacharparenleft}{\kern0pt}{\isasymforall}\isabound{{\isasymGamma}}\ \isabound{a}\ \isabound{b}{\isachardot}{\kern0pt}\ \isavar{ent}\ \isabound{{\isasymGamma}}\ {\isacharparenleft}{\kern0pt}\isaconst{rga{\isachardot}{\kern0pt}trmNe}\ {\isacharparenleft}{\kern0pt}\isaconst{rga{\isachardot}{\kern0pt}trmSuc}\ \isabound{a}{\isacharparenright}{\kern0pt}\ {\isacharparenleft}{\kern0pt}\isaconst{rga{\isachardot}{\kern0pt}trmSuc}\ \isabound{b}{\isacharparenright}{\kern0pt}{\isacharparenright}{\kern0pt}\ {\isasymlongrightarrow}\ \isavar{ent}\ \isabound{{\isasymGamma}}\ {\isacharparenleft}{\kern0pt}\isaconst{rga{\isachardot}{\kern0pt}trmNe}\ \isabound{a}\ \isabound{b}{\isacharparenright}{\kern0pt}{\isacharparenright}{\kern0pt}\ {\isasymand}\ {\isacharparenleft}{\kern0pt}{\isasymforall}\isabound{{\isasymGamma}}\ \isabound{a}{\isachardot}{\kern0pt}\ \isavar{ent}\ \isabound{{\isasymGamma}}\ {\isacharparenleft}{\kern0pt}\isaconst{rga{\isachardot}{\kern0pt}trmNat}\ {\isacharparenleft}{\kern0pt}\isaconst{rga{\isachardot}{\kern0pt}trmSuc}\ \isabound{a}{\isacharparenright}{\kern0pt}{\isacharparenright}{\kern0pt}\ {\isasymlongrightarrow}\ \isavar{ent}\ \isabound{{\isasymGamma}}\ {\isacharparenleft}{\kern0pt}\isaconst{rga{\isachardot}{\kern0pt}trmNat}\ \isabound{a}{\isacharparenright}{\kern0pt}{\isacharparenright}{\kern0pt}{\isacharparenright}{\kern0pt}\ {\isasymand}\ {\isacharparenleft}{\kern0pt}{\isacharparenleft}{\kern0pt}{\isacharparenleft}{\kern0pt}{\isasymforall}\isabound{{\isasymGamma}}\ \isabound{i}\ \isabound{c}\ \isabound{a}{\isachardot}{\kern0pt}\ \isavar{ent}\ \isabound{{\isasymGamma}}\ {\isacharparenleft}{\kern0pt}{\isacharbrackleft}{\kern0pt}\isabound{i}{\isasymZpinj}\isaconst{rga{\isachardot}{\kern0pt}trm{\isadigit{0}}}{\isacharbrackright}{\kern0pt}\isabound{c}{\isacharparenright}{\kern0pt}\ {\isasymlongrightarrow}\ \isavar{ent}\ {\isacharparenleft}{\kern0pt}\isaconst{rga{\isachardot}{\kern0pt}trmNat}\ {\isacharparenleft}{\kern0pt}\isaconst{trmVar}\ \isabound{i}{\isacharparenright}{\kern0pt}\ {\isasymtriangleright}\ \isabound{c}\ {\isasymtriangleright}\ \isabound{{\isasymGamma}}{\isacharparenright}{\kern0pt}\ {\isacharparenleft}{\kern0pt}{\isacharbrackleft}{\kern0pt}\isabound{i}{\isasymZpinj}\isaconst{rga{\isachardot}{\kern0pt}trmSuc}\ {\isacharparenleft}{\kern0pt}\isaconst{trmVar}\ \isabound{i}{\isacharparenright}{\kern0pt}{\isacharbrackright}{\kern0pt}\isabound{c}{\isacharparenright}{\kern0pt}\ {\isasymlongrightarrow}\ \isavar{ent}\ \isabound{{\isasymGamma}}\ {\isacharparenleft}{\kern0pt}\isaconst{rga{\isachardot}{\kern0pt}trmNat}\ \isabound{a}{\isacharparenright}{\kern0pt}\ {\isasymlongrightarrow}\ \isaconst{rga{\isachardot}{\kern0pt}wft}\ \isabound{c}\ {\isasymlongrightarrow}\ {\isasymnot}\ \isaconst{free}\ \isabound{i}\ \isabound{{\isasymGamma}}\ {\isasymlongrightarrow}\ \isavar{ent}\ \isabound{{\isasymGamma}}\ {\isacharparenleft}{\kern0pt}{\isacharbrackleft}{\kern0pt}\isabound{i}{\isasymZpinj}\isabound{a}{\isacharbrackright}{\kern0pt}\isabound{c}{\isacharparenright}{\kern0pt}{\isacharparenright}{\kern0pt}\ {\isasymand}\ {\isacharparenleft}{\kern0pt}{\isasymforall}\isabound{{\isasymGamma}}\ \isabound{p}{\isachardot}{\kern0pt}\ \isavar{ent}\ \isabound{{\isasymGamma}}\ {\isacharparenleft}{\kern0pt}\isaconst{rga{\isachardot}{\kern0pt}trmNat}\ \isaconst{rga{\isachardot}{\kern0pt}trmBot}{\isacharparenright}{\kern0pt}\ {\isasymlongrightarrow}\ \isavar{W}\ \isabound{p}\ {\isasymlongrightarrow}\ \isavar{ent}\ \isabound{{\isasymGamma}}\ \isabound{p}{\isacharparenright}{\kern0pt}{\isacharparenright}{\kern0pt}\ {\isasymand}\ {\isacharparenleft}{\kern0pt}{\isasymforall}\isabound{{\isasymGamma}}\ \isabound{c{\isacharprime}{\kern0pt}}\ \isabound{c}{\isachardot}{\kern0pt}\ \isavar{ent}\ \isabound{{\isasymGamma}}\ \isabound{c{\isacharprime}{\kern0pt}}\ {\isasymlongrightarrow}\ \isavar{HS}\ \isabound{c}\ \isabound{c{\isacharprime}{\kern0pt}}\ {\isasymlongrightarrow}\ \isavar{ent}\ \isabound{{\isasymGamma}}\ \isabound{c}{\isacharparenright}{\kern0pt}\ {\isasymand}\ {\isacharparenleft}{\kern0pt}{\isasymforall}\isabound{{\isasymGamma}}\ \isabound{c}\ \isabound{c{\isacharprime}{\kern0pt}}{\isachardot}{\kern0pt}\ \isavar{ent}\ \isabound{{\isasymGamma}}\ \isabound{c}\ {\isasymlongrightarrow}\ \isavar{HS}\ \isabound{c}\ \isabound{c{\isacharprime}{\kern0pt}}\ {\isasymlongrightarrow}\ \isavar{ent}\ \isabound{{\isasymGamma}}\ \isabound{c{\isacharprime}{\kern0pt}}{\isacharparenright}{\kern0pt}\ {\isasymand}\ {\isacharparenleft}{\kern0pt}{\isasymforall}\isabound{{\isasymGamma}}\ \isabound{c{\isacharprime}{\kern0pt}}\ \isabound{c}{\isachardot}{\kern0pt}\ \isavar{ent}\ \isabound{{\isasymGamma}}\ {\isacharparenleft}{\kern0pt}\isaconst{rga{\isachardot}{\kern0pt}trmNat}\ \isabound{c{\isacharprime}{\kern0pt}}{\isacharparenright}{\kern0pt}\ {\isasymlongrightarrow}\ \isavar{HS}\ \isabound{c}\ \isabound{c{\isacharprime}{\kern0pt}}\ {\isasymlongrightarrow}\ \isavar{ent}\ \isabound{{\isasymGamma}}\ {\isacharparenleft}{\kern0pt}\isaconst{rga{\isachardot}{\kern0pt}trmEq}\ \isabound{c}\ \isabound{c{\isacharprime}{\kern0pt}}{\isacharparenright}{\kern0pt}{\isacharparenright}{\kern0pt}{\isacharparenright}{\kern0pt}\ {\isasymand}\ {\isacharparenleft}{\kern0pt}{\isacharparenleft}{\kern0pt}{\isasymforall}\isabound{{\isasymGamma}}\ \isabound{c}\ \isabound{c{\isacharprime}{\kern0pt}}{\isachardot}{\kern0pt}\ \isavar{ent}\ \isabound{{\isasymGamma}}\ {\isacharparenleft}{\kern0pt}\isaconst{rga{\isachardot}{\kern0pt}trmNeg}\ \isabound{c}{\isacharparenright}{\kern0pt}\ {\isasymlongrightarrow}\ \isavar{HS}\ \isabound{c}\ \isabound{c{\isacharprime}{\kern0pt}}\ {\isasymlongrightarrow}\ \isavar{ent}\ \isabound{{\isasymGamma}}\ {\isacharparenleft}{\kern0pt}\isaconst{rga{\isachardot}{\kern0pt}trmNeg}\ \isabound{c{\isacharprime}{\kern0pt}}{\isacharparenright}{\kern0pt}{\isacharparenright}{\kern0pt}\ {\isasymand}\ {\isacharparenleft}{\kern0pt}{\isasymforall}\isabound{{\isasymGamma}}\ \isabound{m}\ \isabound{h}\ \isabound{g}{\isachardot}{\kern0pt}\ \isavar{ent}\ \isabound{{\isasymGamma}}\ {\isacharparenleft}{\kern0pt}\isaconst{rga{\isachardot}{\kern0pt}trmNat}\ \isabound{m}{\isacharparenright}{\kern0pt}\ {\isasymlongrightarrow}\ \isavar{ent}\ \isabound{{\isasymGamma}}\ {\isacharparenleft}{\kern0pt}\isaconst{rga{\isachardot}{\kern0pt}trmNat}\ {\isacharparenleft}{\kern0pt}\isaconst{rga{\isachardot}{\kern0pt}trmApp}\ {\isacharparenleft}{\kern0pt}\isaconst{rga{\isachardot}{\kern0pt}trmApp}\ \isabound{h}\ \isabound{m}{\isacharparenright}{\kern0pt}\ {\isacharparenleft}{\kern0pt}\isaconst{rga{\isachardot}{\kern0pt}trmApp}\ {\isacharparenleft}{\kern0pt}\isaconst{rga{\isachardot}{\kern0pt}trmApp}\ {\isacharparenleft}{\kern0pt}\isaconst{rga{\isachardot}{\kern0pt}trmApp}\ \isactrlbold R\ \isabound{g}{\isacharparenright}{\kern0pt}\ \isabound{h}{\isacharparenright}{\kern0pt}\ \isabound{m}{\isacharparenright}{\kern0pt}{\isacharparenright}{\kern0pt}{\isacharparenright}{\kern0pt}\ {\isasymlongrightarrow}\ \isavar{W}\ \isabound{g}\ {\isasymlongrightarrow}\ \isavar{ent}\ \isabound{{\isasymGamma}}\ {\isacharparenleft}{\kern0pt}\isaconst{rga{\isachardot}{\kern0pt}trmEq}\ {\isacharparenleft}{\kern0pt}\isaconst{rga{\isachardot}{\kern0pt}trmApp}\ {\isacharparenleft}{\kern0pt}\isaconst{rga{\isachardot}{\kern0pt}trmApp}\ {\isacharparenleft}{\kern0pt}\isaconst{rga{\isachardot}{\kern0pt}trmApp}\ \isactrlbold R\ \isabound{g}{\isacharparenright}{\kern0pt}\ \isabound{h}{\isacharparenright}{\kern0pt}\ {\isacharparenleft}{\kern0pt}\isaconst{rga{\isachardot}{\kern0pt}trmSuc}\ \isabound{m}{\isacharparenright}{\kern0pt}{\isacharparenright}{\kern0pt}\ {\isacharparenleft}{\kern0pt}\isaconst{rga{\isachardot}{\kern0pt}trmApp}\ {\isacharparenleft}{\kern0pt}\isaconst{rga{\isachardot}{\kern0pt}trmApp}\ \isabound{h}\ \isabound{m}{\isacharparenright}{\kern0pt}\ {\isacharparenleft}{\kern0pt}\isaconst{rga{\isachardot}{\kern0pt}trmApp}\ {\isacharparenleft}{\kern0pt}\isaconst{rga{\isachardot}{\kern0pt}trmApp}\ {\isacharparenleft}{\kern0pt}\isaconst{rga{\isachardot}{\kern0pt}trmApp}\ \isactrlbold R\ \isabound{g}{\isacharparenright}{\kern0pt}\ \isabound{h}{\isacharparenright}{\kern0pt}\ \isabound{m}{\isacharparenright}{\kern0pt}{\isacharparenright}{\kern0pt}{\isacharparenright}{\kern0pt}{\isacharparenright}{\kern0pt}\ {\isasymand}\ {\isacharparenleft}{\kern0pt}{\isasymforall}\isabound{{\isasymGamma}}\ \isabound{f}{\isachardot}{\kern0pt}\ \isavar{ent}\ {\isacharparenleft}{\kern0pt}\isaconst{rga{\isachardot}{\kern0pt}trmNat}\ \isactrlbold v\isactrlsub {\isadigit{0}}\ {\isasymtriangleright}\ {\isasymupharpoonleft}\isabound{{\isasymGamma}}{\isacharparenright}{\kern0pt}\ {\isacharparenleft}{\kern0pt}\isaconst{rga{\isachardot}{\kern0pt}trmApp}\ {\isacharparenleft}{\kern0pt}{\isasymupharpoonleft}\isabound{f}{\isacharparenright}{\kern0pt}\ \isactrlbold v\isactrlsub {\isadigit{0}}{\isacharparenright}{\kern0pt}\ {\isasymlongrightarrow}\ \isavar{ent}\ \isabound{{\isasymGamma}}\ {\isacharparenleft}{\kern0pt}\isaconst{rga{\isachardot}{\kern0pt}trmApp}\ \isactrlbold A\ \isabound{f}{\isacharparenright}{\kern0pt}{\isacharparenright}{\kern0pt}{\isacharparenright}{\kern0pt}\ {\isasymand}\ {\isacharparenleft}{\kern0pt}{\isasymforall}\isabound{{\isasymGamma}}\ \isabound{f}\ \isabound{a}{\isachardot}{\kern0pt}\ \isavar{ent}\ \isabound{{\isasymGamma}}\ {\isacharparenleft}{\kern0pt}\isaconst{rga{\isachardot}{\kern0pt}trmApp}\ \isactrlbold A\ \isabound{f}{\isacharparenright}{\kern0pt}\ {\isasymlongrightarrow}\ \isavar{ent}\ \isabound{{\isasymGamma}}\ {\isacharparenleft}{\kern0pt}\isaconst{rga{\isachardot}{\kern0pt}trmNat}\ \isabound{a}{\isacharparenright}{\kern0pt}\ {\isasymlongrightarrow}\ \isavar{ent}\ \isabound{{\isasymGamma}}\ {\isacharparenleft}{\kern0pt}\isaconst{rga{\isachardot}{\kern0pt}trmApp}\ \isabound{f}\ \isabound{a}{\isacharparenright}{\kern0pt}{\isacharparenright}{\kern0pt}\ {\isasymand}\ {\isacharparenleft}{\kern0pt}{\isasymforall}\isabound{{\isasymGamma}}\ \isabound{f}\ \isabound{a}{\isachardot}{\kern0pt}\ \isavar{ent}\ \isabound{{\isasymGamma}}\ {\isacharparenleft}{\kern0pt}\isaconst{rga{\isachardot}{\kern0pt}trmNeg}\ {\isacharparenleft}{\kern0pt}\isaconst{rga{\isachardot}{\kern0pt}trmApp}\ \isabound{f}\ \isabound{a}{\isacharparenright}{\kern0pt}{\isacharparenright}{\kern0pt}\ {\isasymlongrightarrow}\ \isavar{ent}\ \isabound{{\isasymGamma}}\ {\isacharparenleft}{\kern0pt}\isaconst{rga{\isachardot}{\kern0pt}trmNat}\ \isabound{a}{\isacharparenright}{\kern0pt}\ {\isasymlongrightarrow}\ \isavar{ent}\ \isabound{{\isasymGamma}}\ {\isacharparenleft}{\kern0pt}\isaconst{rga{\isachardot}{\kern0pt}trmNeg}\ {\isacharparenleft}{\kern0pt}\isaconst{rga{\isachardot}{\kern0pt}trmApp}\ \isactrlbold A\ \isabound{f}{\isacharparenright}{\kern0pt}{\isacharparenright}{\kern0pt}{\isacharparenright}{\kern0pt}\ {\isasymand}\ {\isacharparenleft}{\kern0pt}{\isasymforall}\isabound{{\isasymGamma}}\ \isabound{f}\ \isabound{c}{\isachardot}{\kern0pt}\ \isavar{ent}\ \isabound{{\isasymGamma}}\ {\isacharparenleft}{\kern0pt}\isaconst{rga{\isachardot}{\kern0pt}trmNeg}\ {\isacharparenleft}{\kern0pt}\isaconst{rga{\isachardot}{\kern0pt}trmApp}\ \isactrlbold A\ \isabound{f}{\isacharparenright}{\kern0pt}{\isacharparenright}{\kern0pt}\ {\isasymlongrightarrow}\ \isavar{ent}\ {\isacharparenleft}{\kern0pt}\isaconst{rga{\isachardot}{\kern0pt}trmNat}\ \isactrlbold v\isactrlsub {\isadigit{0}}\ {\isasymtriangleright}\ \isaconst{rga{\isachardot}{\kern0pt}trmNeg}\ {\isacharparenleft}{\kern0pt}\isaconst{rga{\isachardot}{\kern0pt}trmApp}\ {\isacharparenleft}{\kern0pt}{\isasymupharpoonleft}\isabound{f}{\isacharparenright}{\kern0pt}\ \isactrlbold v\isactrlsub {\isadigit{0}}{\isacharparenright}{\kern0pt}\ {\isasymtriangleright}\ {\isasymupharpoonleft}\isabound{{\isasymGamma}}{\isacharparenright}{\kern0pt}\ {\isacharparenleft}{\kern0pt}{\isasymupharpoonleft}\isabound{c}{\isacharparenright}{\kern0pt}\ {\isasymlongrightarrow}\ \isavar{ent}\ \isabound{{\isasymGamma}}\ \isabound{c}{\isacharparenright}{\kern0pt}}%
}%
\SNIP{Hybrids-Paper-Statements:thm:gd-imp-def-0}{%
\isakeywordONE{thm}\isamarkupfalse%
\ gd{\isacharunderscore}{\kern0pt}imp{\isacharunderscore}{\kern0pt}def%
\isanewline%
}%
\SNIP{Hybrids-Paper-Statements:thm:gd-imp-def-1}{%
\isa{\isaconst{gd{\isacharunderscore}{\kern0pt}imp}\ \isavar{wff}\ \isavar{entails}\ \isavar{trmTypeTrue}\ \isavar{trmTypeFalse}\ \isavar{trmImp}\ {\isasymequiv}\ {\isacharparenleft}{\kern0pt}{\isacharparenleft}{\kern0pt}{\isasymforall}\isabound{{\isasymGamma}}\ \isabound{a}\ \isabound{b}{\isachardot}{\kern0pt}\ \isavar{entails}\ \isabound{{\isasymGamma}}\ {\isacharparenleft}{\kern0pt}\isavar{trmTypeFalse}\ \isabound{a}{\isacharparenright}{\kern0pt}\ {\isasymlongrightarrow}\ \isavar{wff}\ \isabound{b}\ {\isasymlongrightarrow}\ \isavar{entails}\ \isabound{{\isasymGamma}}\ {\isacharparenleft}{\kern0pt}\isavar{trmTypeTrue}\ {\isacharparenleft}{\kern0pt}\isavar{trmImp}\ \isabound{a}\ \isabound{b}{\isacharparenright}{\kern0pt}{\isacharparenright}{\kern0pt}{\isacharparenright}{\kern0pt}\ {\isasymand}\ {\isacharparenleft}{\kern0pt}{\isasymforall}\isabound{{\isasymGamma}}\ \isabound{b}\ \isabound{a}{\isachardot}{\kern0pt}\ \isavar{entails}\ \isabound{{\isasymGamma}}\ {\isacharparenleft}{\kern0pt}\isavar{trmTypeTrue}\ \isabound{b}{\isacharparenright}{\kern0pt}\ {\isasymlongrightarrow}\ \isavar{wff}\ \isabound{a}\ {\isasymlongrightarrow}\ \isavar{entails}\ \isabound{{\isasymGamma}}\ {\isacharparenleft}{\kern0pt}\isavar{trmTypeTrue}\ {\isacharparenleft}{\kern0pt}\isavar{trmImp}\ \isabound{a}\ \isabound{b}{\isacharparenright}{\kern0pt}{\isacharparenright}{\kern0pt}{\isacharparenright}{\kern0pt}\ {\isasymand}\ {\isacharparenleft}{\kern0pt}{\isasymforall}\isabound{{\isasymGamma}}\ \isabound{a}\ \isabound{b}\ \isabound{c}{\isachardot}{\kern0pt}\ \isavar{entails}\ \isabound{{\isasymGamma}}\ {\isacharparenleft}{\kern0pt}\isavar{trmTypeTrue}\ {\isacharparenleft}{\kern0pt}\isavar{trmImp}\ \isabound{a}\ \isabound{b}{\isacharparenright}{\kern0pt}{\isacharparenright}{\kern0pt}\ {\isasymlongrightarrow}\ \isavar{entails}\ {\isacharparenleft}{\kern0pt}\isavar{trmTypeFalse}\ \isabound{a}\ {\isasymtriangleright}\ \isabound{{\isasymGamma}}{\isacharparenright}{\kern0pt}\ \isabound{c}\ {\isasymlongrightarrow}\ \isavar{entails}\ {\isacharparenleft}{\kern0pt}\isavar{trmTypeTrue}\ \isabound{b}\ {\isasymtriangleright}\ \isabound{{\isasymGamma}}{\isacharparenright}{\kern0pt}\ \isabound{c}\ {\isasymlongrightarrow}\ \isavar{entails}\ \isabound{{\isasymGamma}}\ \isabound{c}{\isacharparenright}{\kern0pt}{\isacharparenright}{\kern0pt}\ {\isasymand}\ {\isacharparenleft}{\kern0pt}{\isasymforall}\isabound{{\isasymGamma}}\ \isabound{a}\ \isabound{b}{\isachardot}{\kern0pt}\ \isavar{entails}\ \isabound{{\isasymGamma}}\ {\isacharparenleft}{\kern0pt}\isavar{trmTypeTrue}\ \isabound{a}{\isacharparenright}{\kern0pt}\ {\isasymlongrightarrow}\ \isavar{entails}\ \isabound{{\isasymGamma}}\ {\isacharparenleft}{\kern0pt}\isavar{trmTypeFalse}\ \isabound{b}{\isacharparenright}{\kern0pt}\ {\isasymlongrightarrow}\ \isavar{entails}\ \isabound{{\isasymGamma}}\ {\isacharparenleft}{\kern0pt}\isavar{trmTypeFalse}\ {\isacharparenleft}{\kern0pt}\isavar{trmImp}\ \isabound{a}\ \isabound{b}{\isacharparenright}{\kern0pt}{\isacharparenright}{\kern0pt}{\isacharparenright}{\kern0pt}\ {\isasymand}\ {\isacharparenleft}{\kern0pt}{\isasymforall}\isabound{{\isasymGamma}}\ \isabound{a}\ \isabound{b}{\isachardot}{\kern0pt}\ \isavar{entails}\ \isabound{{\isasymGamma}}\ {\isacharparenleft}{\kern0pt}\isavar{trmTypeFalse}\ {\isacharparenleft}{\kern0pt}\isavar{trmImp}\ \isabound{a}\ \isabound{b}{\isacharparenright}{\kern0pt}{\isacharparenright}{\kern0pt}\ {\isasymlongrightarrow}\ \isavar{entails}\ \isabound{{\isasymGamma}}\ {\isacharparenleft}{\kern0pt}\isavar{trmTypeTrue}\ \isabound{a}{\isacharparenright}{\kern0pt}{\isacharparenright}{\kern0pt}\ {\isasymand}\ {\isacharparenleft}{\kern0pt}{\isasymforall}\isabound{{\isasymGamma}}\ \isabound{a}\ \isabound{b}{\isachardot}{\kern0pt}\ \isavar{entails}\ \isabound{{\isasymGamma}}\ {\isacharparenleft}{\kern0pt}\isavar{trmTypeFalse}\ {\isacharparenleft}{\kern0pt}\isavar{trmImp}\ \isabound{a}\ \isabound{b}{\isacharparenright}{\kern0pt}{\isacharparenright}{\kern0pt}\ {\isasymlongrightarrow}\ \isavar{entails}\ \isabound{{\isasymGamma}}\ {\isacharparenleft}{\kern0pt}\isavar{trmTypeFalse}\ \isabound{b}{\isacharparenright}{\kern0pt}{\isacharparenright}{\kern0pt}}%
}%
\SNIP{Hybrids-Paper-Statements:thm:fo-struct-nind-def-0}{%
\isakeywordONE{thm}\isamarkupfalse%
\ fo{\isacharunderscore}{\kern0pt}struct{\isacharunderscore}{\kern0pt}nind{\isacharunderscore}{\kern0pt}def%
\isanewline%
}%
\SNIP{Hybrids-Paper-Statements:thm:fo-struct-nind-def-1}{%
\isa{\isaconst{fo{\isacharunderscore}{\kern0pt}struct{\isacharunderscore}{\kern0pt}nind}\ \isavar{W}\ \isavar{HS}\ \isavar{ent}\ \isavar{Dm}\ \isavar{Eq}\ \isavar{Qf}\ \isavar{Ep}\ \isavar{ehC}\ \isavar{etC}\ \isavar{E{\isadigit{0}}{\isachardot}{\kern0pt}{\isadigit{0}}}\ \isavar{Cn}\ \isavar{At}\ {\isasymequiv}\ \isaconst{fo{\isacharunderscore}{\kern0pt}struct}\ \isavar{W}\ \isavar{HS}\ \isavar{ent}\ \isavar{Dm}\ \isavar{Eq}\ \isavar{Qf}\ \isavar{Ep}\ \isavar{ehC}\ \isavar{etC}\ \isavar{E{\isadigit{0}}{\isachardot}{\kern0pt}{\isadigit{0}}}\ \isavar{Cn}\ \isavar{At}\ {\isasymand}\ \isaconst{gcalc{\isacharunderscore}{\kern0pt}sig{\isacharunderscore}{\kern0pt}nind}\ \isavar{W}\ \isavar{HS}\ \isavar{ent}\ {\isasymand}\ \isaconst{fo{\isacharunderscore}{\kern0pt}struct{\isacharunderscore}{\kern0pt}nind{\isacharunderscore}{\kern0pt}axioms}\ \isavar{W}\ \isavar{ent}\ \isavar{Dm}\ \isavar{Qf}\ \isavar{At}}%
}%
\SNIP{Hybrids-Paper-Statements:thm:fo-struct-nind-axioms-def-0}{%
\isakeywordONE{thm}\isamarkupfalse%
\ fo{\isacharunderscore}{\kern0pt}struct{\isacharunderscore}{\kern0pt}nind{\isacharunderscore}{\kern0pt}axioms{\isacharunderscore}{\kern0pt}def%
\isanewline%
}%
\SNIP{Hybrids-Paper-Statements:thm:fo-struct-nind-axioms-def-1}{%
\isa{\isaconst{fo{\isacharunderscore}{\kern0pt}struct{\isacharunderscore}{\kern0pt}nind{\isacharunderscore}{\kern0pt}axioms}\ \isavar{W}\ \isavar{ent}\ \isavar{Dm}\ \isavar{Qf}\ \isavar{At}\ {\isasymequiv}\ {\isacharparenleft}{\kern0pt}{\isasymforall}\isabound{{\isasymGamma}}\ \isabound{f}{\isachardot}{\kern0pt}\ \isavar{ent}\ \isabound{{\isasymGamma}}\ {\isacharparenleft}{\kern0pt}\isavar{Qf}\ {\isacharparenleft}{\kern0pt}\isactrlbold {\isasymlambda}\isaconst{rga{\isachardot}{\kern0pt}trmTypeBool}\ {\isacharparenleft}{\kern0pt}\isaconst{rga{\isachardot}{\kern0pt}trmApp}\ {\isacharparenleft}{\kern0pt}{\isasymupharpoonleft}\isabound{f}{\isacharparenright}{\kern0pt}\ \isactrlbold v\isactrlsub {\isadigit{0}}{\isacharparenright}{\kern0pt}{\isacharparenright}{\kern0pt}{\isacharparenright}{\kern0pt}\ {\isasymlongrightarrow}\ \isavar{ent}\ \isabound{{\isasymGamma}}\ {\isacharparenleft}{\kern0pt}\isaconst{rga{\isachardot}{\kern0pt}trmTypeBool}\ {\isacharparenleft}{\kern0pt}\isavar{Qf}\ \isabound{f}{\isacharparenright}{\kern0pt}{\isacharparenright}{\kern0pt}{\isacharparenright}{\kern0pt}\ {\isasymand}\ {\isacharparenleft}{\kern0pt}{\isasymforall}\isabound{{\isasymGamma}}\ \isabound{c}\ \isabound{e}{\isachardot}{\kern0pt}\ \isaconst{wfcW}\ \isavar{W}\ \isabound{{\isasymGamma}}\ {\isasymlongrightarrow}\ \isavar{ent}\ \isabound{{\isasymGamma}}\ {\isacharparenleft}{\kern0pt}\isaconst{rga{\isachardot}{\kern0pt}trmNat}\ \isabound{c}{\isacharparenright}{\kern0pt}\ {\isasymlongrightarrow}\ \isaconst{rga{\isachardot}{\kern0pt}wft}\ \isabound{c}\ {\isasymlongrightarrow}\ \isavar{ent}\ \isabound{{\isasymGamma}}\ {\isacharparenleft}{\kern0pt}\isavar{Dm}\ \isabound{e}{\isacharparenright}{\kern0pt}\ {\isasymlongrightarrow}\ \isavar{ent}\ \isabound{{\isasymGamma}}\ {\isacharparenleft}{\kern0pt}\isaconst{rga{\isachardot}{\kern0pt}trmTypeBool}\ {\isacharparenleft}{\kern0pt}\isavar{At}\ \isabound{c}\ \isabound{e}{\isacharparenright}{\kern0pt}{\isacharparenright}{\kern0pt}{\isacharparenright}{\kern0pt}}%
}%
\SNIP{Hybrids-Paper-Statements:thm:sig-model-def-0}{%
\isakeywordONE{thm}\isamarkupfalse%
\ sig{\isacharunderscore}{\kern0pt}model{\isacharunderscore}{\kern0pt}def%
\isanewline%
}%
\SNIP{Hybrids-Paper-Statements:thm:sig-model-def-1}{%
\isa{\isaconst{sig{\isacharunderscore}{\kern0pt}model}\ \isavar{W}\ \isavar{HS}\ \isavar{M}\ {\isasymequiv}\ \isaconst{gsig}\ \isavar{W}\ \isavar{HS}\ {\isasymand}\ \isaconst{sig{\isacharunderscore}{\kern0pt}model{\isacharunderscore}{\kern0pt}axioms}\ \isavar{W}\ \isavar{HS}\ \isavar{M}}%
}%
\SNIP{Hybrids-Paper-Statements:thm:sig-model-axioms-def-0}{%
\isakeywordONE{thm}\isamarkupfalse%
\ sig{\isacharunderscore}{\kern0pt}model{\isacharunderscore}{\kern0pt}axioms{\isacharunderscore}{\kern0pt}def%
\isanewline%
}%
\SNIP{Hybrids-Paper-Statements:thm:sig-model-axioms-def-1}{%
\isa{\isaconst{sig{\isacharunderscore}{\kern0pt}model{\isacharunderscore}{\kern0pt}axioms}\ \isavar{W}\ \isavar{HS}\ \isavar{M}\ {\isasymequiv}\ {\isacharparenleft}{\kern0pt}{\isacharparenleft}{\kern0pt}{\isacharparenleft}{\kern0pt}{\isacharparenleft}{\kern0pt}{\isasymforall}\isabound{e}\ \isabound{t}\ \isabound{r}\ \isabound{r{\isacharprime}{\kern0pt}}{\isachardot}{\kern0pt}\ \isavar{M}\ \isabound{e}\ \isabound{t}\ \isabound{r}\ {\isasymlongrightarrow}\ \isavar{M}\ \isabound{e}\ \isabound{t}\ \isabound{r{\isacharprime}{\kern0pt}}\ {\isasymlongrightarrow}\ \isabound{r{\isacharprime}{\kern0pt}}\ {\isacharequal}{\kern0pt}\ \isabound{r}{\isacharparenright}{\kern0pt}\ {\isasymand}\ {\isacharparenleft}{\kern0pt}{\isasymforall}\isabound{e}\ \isabound{r}{\isachardot}{\kern0pt}\ \isavar{M}\ \isabound{e}\ \isaconst{rga{\isachardot}{\kern0pt}trm{\isadigit{0}}}\ \isabound{r}\ {\isasymlongrightarrow}\ \isabound{r}\ {\isacharequal}{\kern0pt}\ {\isadigit{0}}{\isacharparenright}{\kern0pt}{\isacharparenright}{\kern0pt}\ {\isasymand}\ {\isacharparenleft}{\kern0pt}{\isasymforall}\isabound{e}\ \isabound{a}\ \isabound{r}{\isachardot}{\kern0pt}\ \isavar{M}\ \isabound{e}\ {\isacharparenleft}{\kern0pt}\isaconst{rga{\isachardot}{\kern0pt}trmSuc}\ \isabound{a}{\isacharparenright}{\kern0pt}\ \isabound{r}\ {\isasymlongrightarrow}\ {\isacharparenleft}{\kern0pt}{\isasymexists}\isabound{ra}{\isachardot}{\kern0pt}\ \isabound{r}\ {\isacharequal}{\kern0pt}\ \isaconst{Suc}\ \isabound{ra}\ {\isasymand}\ \isavar{M}\ \isabound{e}\ \isabound{a}\ \isabound{ra}{\isacharparenright}{\kern0pt}{\isacharparenright}{\kern0pt}\ {\isasymand}\ {\isacharparenleft}{\kern0pt}{\isasymforall}\isabound{e}\ \isabound{a}\ \isabound{b}\ \isabound{r}{\isachardot}{\kern0pt}\ \isavar{M}\ \isabound{e}\ {\isacharparenleft}{\kern0pt}\isaconst{rga{\isachardot}{\kern0pt}trmEq}\ \isabound{a}\ \isabound{b}{\isacharparenright}{\kern0pt}\ \isabound{r}\ {\isasymlongrightarrow}\ {\isacharparenleft}{\kern0pt}{\isasymexists}\isabound{na}\ \isabound{nb}{\isachardot}{\kern0pt}\ \isavar{M}\ \isabound{e}\ \isabound{a}\ \isabound{na}\ {\isasymand}\ \isavar{M}\ \isabound{e}\ \isabound{b}\ \isabound{nb}\ {\isasymand}\ \isabound{r}\ {\isacharequal}{\kern0pt}\ {\isasymlbrace}\isabound{na}\ {\isacharequal}{\kern0pt}\ \isabound{nb}{\isasymrbrace}{\isacharparenright}{\kern0pt}{\isacharparenright}{\kern0pt}\ {\isasymand}\ {\isacharparenleft}{\kern0pt}{\isasymforall}\isabound{e}\ \isabound{a}\ \isabound{r}{\isachardot}{\kern0pt}\ \isavar{M}\ \isabound{e}\ {\isacharparenleft}{\kern0pt}\isaconst{rga{\isachardot}{\kern0pt}trmNeg}\ \isabound{a}{\isacharparenright}{\kern0pt}\ \isabound{r}\ {\isasymlongrightarrow}\ {\isacharparenleft}{\kern0pt}{\isasymexists}\isabound{b}{\isachardot}{\kern0pt}\ \isavar{M}\ \isabound{e}\ \isabound{a}\ {\isasymlbrace}\isabound{b}{\isasymrbrace}\ {\isasymand}\ \isabound{r}\ {\isacharequal}{\kern0pt}\ {\isasymlbrace}{\isasymnot}\ \isabound{b}{\isasymrbrace}{\isacharparenright}{\kern0pt}{\isacharparenright}{\kern0pt}{\isacharparenright}{\kern0pt}\ {\isasymand}\ {\isacharparenleft}{\kern0pt}{\isacharparenleft}{\kern0pt}{\isasymforall}\isabound{e}\ \isabound{a}\ \isabound{b}\ \isabound{r}{\isachardot}{\kern0pt}\ \isavar{M}\ \isabound{e}\ {\isacharparenleft}{\kern0pt}\isaconst{rga{\isachardot}{\kern0pt}trmOr}\ \isabound{a}\ \isabound{b}{\isacharparenright}{\kern0pt}\ \isabound{r}\ {\isasymlongrightarrow}\ \isavar{M}\ \isabound{e}\ \isabound{a}\ {\isasymlbrace}\isaconst{True}{\isasymrbrace}\ {\isasymand}\ \isabound{r}\ {\isacharequal}{\kern0pt}\ {\isasymlbrace}\isaconst{True}{\isasymrbrace}\ {\isasymor}\ \isavar{M}\ \isabound{e}\ \isabound{b}\ {\isasymlbrace}\isaconst{True}{\isasymrbrace}\ {\isasymand}\ \isabound{r}\ {\isacharequal}{\kern0pt}\ {\isasymlbrace}\isaconst{True}{\isasymrbrace}\ {\isasymor}\ \isavar{M}\ \isabound{e}\ \isabound{a}\ {\isasymlbrace}\isaconst{False}{\isasymrbrace}\ {\isasymand}\ \isavar{M}\ \isabound{e}\ \isabound{b}\ {\isasymlbrace}\isaconst{False}{\isasymrbrace}\ {\isasymand}\ \isabound{r}\ {\isacharequal}{\kern0pt}\ {\isasymlbrace}\isaconst{False}{\isasymrbrace}{\isacharparenright}{\kern0pt}\ {\isasymand}\ {\isacharparenleft}{\kern0pt}{\isasymforall}\isabound{e}\ \isabound{r}{\isachardot}{\kern0pt}\ {\isasymnot}\ \isavar{M}\ \isabound{e}\ \isaconst{rga{\isachardot}{\kern0pt}trmBot}\ \isabound{r}{\isacharparenright}{\kern0pt}\ {\isasymand}\ {\isacharparenleft}{\kern0pt}{\isasymforall}\isabound{e}{\isachardot}{\kern0pt}\ \isavar{M}\ \isabound{e}\ \isaconst{rga{\isachardot}{\kern0pt}trm{\isadigit{0}}}\ {\isadigit{0}}{\isacharparenright}{\kern0pt}{\isacharparenright}{\kern0pt}\ {\isasymand}\ {\isacharparenleft}{\kern0pt}{\isasymforall}\isabound{e}\ \isabound{a}\ \isabound{ra}{\isachardot}{\kern0pt}\ \isavar{M}\ \isabound{e}\ \isabound{a}\ \isabound{ra}\ {\isasymlongrightarrow}\ \isavar{M}\ \isabound{e}\ {\isacharparenleft}{\kern0pt}\isaconst{rga{\isachardot}{\kern0pt}trmSuc}\ \isabound{a}{\isacharparenright}{\kern0pt}\ {\isacharparenleft}{\kern0pt}\isaconst{Suc}\ \isabound{ra}{\isacharparenright}{\kern0pt}{\isacharparenright}{\kern0pt}\ {\isasymand}\ {\isacharparenleft}{\kern0pt}{\isasymforall}\isabound{e}\ \isabound{a}\ \isabound{na}\ \isabound{b}\ \isabound{nb}{\isachardot}{\kern0pt}\ \isavar{M}\ \isabound{e}\ \isabound{a}\ \isabound{na}\ {\isasymlongrightarrow}\ \isavar{M}\ \isabound{e}\ \isabound{b}\ \isabound{nb}\ {\isasymlongrightarrow}\ \isavar{M}\ \isabound{e}\ {\isacharparenleft}{\kern0pt}\isaconst{rga{\isachardot}{\kern0pt}trmEq}\ \isabound{a}\ \isabound{b}{\isacharparenright}{\kern0pt}\ {\isasymlbrace}\isabound{na}\ {\isacharequal}{\kern0pt}\ \isabound{nb}{\isasymrbrace}{\isacharparenright}{\kern0pt}\ {\isasymand}\ {\isacharparenleft}{\kern0pt}{\isasymforall}\isabound{e}\ \isabound{a}{\isachardot}{\kern0pt}\ \isavar{M}\ \isabound{e}\ \isabound{a}\ {\isasymlbrace}\isaconst{False}{\isasymrbrace}\ {\isasymlongrightarrow}\ \isavar{M}\ \isabound{e}\ {\isacharparenleft}{\kern0pt}\isaconst{rga{\isachardot}{\kern0pt}trmNeg}\ \isabound{a}{\isacharparenright}{\kern0pt}\ {\isasymlbrace}\isaconst{True}{\isasymrbrace}{\isacharparenright}{\kern0pt}{\isacharparenright}{\kern0pt}\ {\isasymand}\ {\isacharparenleft}{\kern0pt}{\isacharparenleft}{\kern0pt}{\isacharparenleft}{\kern0pt}{\isasymforall}\isabound{e}\ \isabound{a}{\isachardot}{\kern0pt}\ \isavar{M}\ \isabound{e}\ \isabound{a}\ {\isasymlbrace}\isaconst{True}{\isasymrbrace}\ {\isasymlongrightarrow}\ \isavar{M}\ \isabound{e}\ {\isacharparenleft}{\kern0pt}\isaconst{rga{\isachardot}{\kern0pt}trmNeg}\ \isabound{a}{\isacharparenright}{\kern0pt}\ {\isasymlbrace}\isaconst{False}{\isasymrbrace}{\isacharparenright}{\kern0pt}\ {\isasymand}\ {\isacharparenleft}{\kern0pt}{\isasymforall}\isabound{e}\ \isabound{a}\ \isabound{b}{\isachardot}{\kern0pt}\ \isavar{M}\ \isabound{e}\ \isabound{a}\ {\isasymlbrace}\isaconst{True}{\isasymrbrace}\ {\isasymlongrightarrow}\ \isavar{M}\ \isabound{e}\ {\isacharparenleft}{\kern0pt}\isaconst{rga{\isachardot}{\kern0pt}trmOr}\ \isabound{a}\ \isabound{b}{\isacharparenright}{\kern0pt}\ {\isasymlbrace}\isaconst{True}{\isasymrbrace}{\isacharparenright}{\kern0pt}\ {\isasymand}\ {\isacharparenleft}{\kern0pt}{\isasymforall}\isabound{e}\ \isabound{b}\ \isabound{a}{\isachardot}{\kern0pt}\ \isavar{M}\ \isabound{e}\ \isabound{b}\ {\isasymlbrace}\isaconst{True}{\isasymrbrace}\ {\isasymlongrightarrow}\ \isavar{M}\ \isabound{e}\ {\isacharparenleft}{\kern0pt}\isaconst{rga{\isachardot}{\kern0pt}trmOr}\ \isabound{a}\ \isabound{b}{\isacharparenright}{\kern0pt}\ {\isasymlbrace}\isaconst{True}{\isasymrbrace}{\isacharparenright}{\kern0pt}{\isacharparenright}{\kern0pt}\ {\isasymand}\ {\isacharparenleft}{\kern0pt}{\isasymforall}\isabound{e}\ \isabound{a}\ \isabound{b}{\isachardot}{\kern0pt}\ \isavar{M}\ \isabound{e}\ \isabound{a}\ {\isasymlbrace}\isaconst{False}{\isasymrbrace}\ {\isasymlongrightarrow}\ \isavar{M}\ \isabound{e}\ \isabound{b}\ {\isasymlbrace}\isaconst{False}{\isasymrbrace}\ {\isasymlongrightarrow}\ \isavar{M}\ \isabound{e}\ {\isacharparenleft}{\kern0pt}\isaconst{rga{\isachardot}{\kern0pt}trmOr}\ \isabound{a}\ \isabound{b}{\isacharparenright}{\kern0pt}\ {\isasymlbrace}\isaconst{False}{\isasymrbrace}{\isacharparenright}{\kern0pt}\ {\isasymand}\ {\isacharparenleft}{\kern0pt}{\isasymforall}\isabound{e}\ \isabound{u}{\isachardot}{\kern0pt}\ {\isacharparenleft}{\kern0pt}{\isasymforall}\isabound{n}{\isachardot}{\kern0pt}\ \isavar{M}\ \isabound{e}\ {\isacharparenleft}{\kern0pt}\isaconst{rga{\isachardot}{\kern0pt}trmApp}\ \isabound{u}\ {\isacharparenleft}{\kern0pt}\isaconst{rga{\isachardot}{\kern0pt}trm{\isacharunderscore}{\kern0pt}num}\ \isabound{n}{\isacharparenright}{\kern0pt}{\isacharparenright}{\kern0pt}\ {\isasymlbrace}\isaconst{True}{\isasymrbrace}{\isacharparenright}{\kern0pt}\ {\isasymlongrightarrow}\ \isavar{M}\ \isabound{e}\ {\isacharparenleft}{\kern0pt}\isaconst{rga{\isachardot}{\kern0pt}trmApp}\ \isactrlbold A\ \isabound{u}{\isacharparenright}{\kern0pt}\ {\isasymlbrace}\isaconst{True}{\isasymrbrace}{\isacharparenright}{\kern0pt}\ {\isasymand}\ {\isacharparenleft}{\kern0pt}{\isasymforall}\isabound{e}\ \isabound{u}\ \isabound{i}{\isachardot}{\kern0pt}\ \isavar{M}\ \isabound{e}\ {\isacharparenleft}{\kern0pt}\isaconst{rga{\isachardot}{\kern0pt}trmApp}\ \isabound{u}\ {\isacharparenleft}{\kern0pt}\isaconst{rga{\isachardot}{\kern0pt}trm{\isacharunderscore}{\kern0pt}num}\ \isabound{i}{\isacharparenright}{\kern0pt}{\isacharparenright}{\kern0pt}\ {\isasymlbrace}\isaconst{False}{\isasymrbrace}\ {\isasymlongrightarrow}\ \isavar{M}\ \isabound{e}\ {\isacharparenleft}{\kern0pt}\isaconst{rga{\isachardot}{\kern0pt}trmApp}\ \isactrlbold A\ \isabound{u}{\isacharparenright}{\kern0pt}\ {\isasymlbrace}\isaconst{False}{\isasymrbrace}{\isacharparenright}{\kern0pt}{\isacharparenright}{\kern0pt}\ {\isasymand}\ {\isacharparenleft}{\kern0pt}{\isacharparenleft}{\kern0pt}{\isasymforall}\isabound{e}\ \isabound{u}\ \isabound{r}{\isachardot}{\kern0pt}\ \isavar{M}\ \isabound{e}\ {\isacharparenleft}{\kern0pt}\isaconst{rga{\isachardot}{\kern0pt}trmApp}\ \isactrlbold A\ \isabound{u}{\isacharparenright}{\kern0pt}\ \isabound{r}\ {\isasymlongrightarrow}\ \isabound{r}\ {\isacharequal}{\kern0pt}\ {\isasymlbrace}\isaconst{True}{\isasymrbrace}\ {\isasymand}\ {\isacharparenleft}{\kern0pt}{\isasymforall}\isabound{n}{\isachardot}{\kern0pt}\ \isavar{M}\ \isabound{e}\ {\isacharparenleft}{\kern0pt}\isaconst{rga{\isachardot}{\kern0pt}trmApp}\ \isabound{u}\ {\isacharparenleft}{\kern0pt}\isaconst{rga{\isachardot}{\kern0pt}trm{\isacharunderscore}{\kern0pt}num}\ \isabound{n}{\isacharparenright}{\kern0pt}{\isacharparenright}{\kern0pt}\ {\isasymlbrace}\isaconst{True}{\isasymrbrace}{\isacharparenright}{\kern0pt}\ {\isasymor}\ \isabound{r}\ {\isacharequal}{\kern0pt}\ {\isasymlbrace}\isaconst{False}{\isasymrbrace}\ {\isasymand}\ {\isacharparenleft}{\kern0pt}{\isasymexists}\isabound{i}{\isachardot}{\kern0pt}\ \isavar{M}\ \isabound{e}\ {\isacharparenleft}{\kern0pt}\isaconst{rga{\isachardot}{\kern0pt}trmApp}\ \isabound{u}\ {\isacharparenleft}{\kern0pt}\isaconst{rga{\isachardot}{\kern0pt}trm{\isacharunderscore}{\kern0pt}num}\ \isabound{i}{\isacharparenright}{\kern0pt}{\isacharparenright}{\kern0pt}\ {\isasymlbrace}\isaconst{False}{\isasymrbrace}{\isacharparenright}{\kern0pt}{\isacharparenright}{\kern0pt}\ {\isasymand}\ {\isacharparenleft}{\kern0pt}{\isasymforall}\isabound{e}\ \isabound{m}\ \isabound{k}\ \isabound{h}\ \isabound{g}\ \isabound{r}{\isachardot}{\kern0pt}\ \isavar{M}\ \isabound{e}\ \isabound{m}\ {\isacharparenleft}{\kern0pt}\isaconst{Suc}\ \isabound{k}{\isacharparenright}{\kern0pt}\ {\isasymlongrightarrow}\ \isavar{M}\ \isabound{e}\ {\isacharparenleft}{\kern0pt}\isaconst{rga{\isachardot}{\kern0pt}trmApp}\ {\isacharparenleft}{\kern0pt}\isaconst{rga{\isachardot}{\kern0pt}trmApp}\ \isabound{h}\ {\isacharparenleft}{\kern0pt}\isaconst{rga{\isachardot}{\kern0pt}trm{\isacharunderscore}{\kern0pt}num}\ \isabound{k}{\isacharparenright}{\kern0pt}{\isacharparenright}{\kern0pt}\ {\isacharparenleft}{\kern0pt}\isaconst{rga{\isachardot}{\kern0pt}trmApp}\ {\isacharparenleft}{\kern0pt}\isaconst{rga{\isachardot}{\kern0pt}trmApp}\ {\isacharparenleft}{\kern0pt}\isaconst{rga{\isachardot}{\kern0pt}trmApp}\ \isactrlbold R\ \isabound{g}{\isacharparenright}{\kern0pt}\ \isabound{h}{\isacharparenright}{\kern0pt}\ {\isacharparenleft}{\kern0pt}\isaconst{rga{\isachardot}{\kern0pt}trm{\isacharunderscore}{\kern0pt}num}\ \isabound{k}{\isacharparenright}{\kern0pt}{\isacharparenright}{\kern0pt}{\isacharparenright}{\kern0pt}\ \isabound{r}\ {\isasymlongrightarrow}\ \isavar{M}\ \isabound{e}\ {\isacharparenleft}{\kern0pt}\isaconst{rga{\isachardot}{\kern0pt}trmApp}\ {\isacharparenleft}{\kern0pt}\isaconst{rga{\isachardot}{\kern0pt}trmApp}\ {\isacharparenleft}{\kern0pt}\isaconst{rga{\isachardot}{\kern0pt}trmApp}\ \isactrlbold R\ \isabound{g}{\isacharparenright}{\kern0pt}\ \isabound{h}{\isacharparenright}{\kern0pt}\ \isabound{m}{\isacharparenright}{\kern0pt}\ \isabound{r}{\isacharparenright}{\kern0pt}\ {\isasymand}\ {\isacharparenleft}{\kern0pt}{\isasymforall}\isabound{c}\ \isabound{c{\isacharprime}{\kern0pt}}\ \isabound{e}\ \isabound{r}{\isachardot}{\kern0pt}\ \isavar{HS}\ \isabound{c}\ \isabound{c{\isacharprime}{\kern0pt}}\ {\isasymlongrightarrow}\ \isavar{M}\ \isabound{e}\ \isabound{c{\isacharprime}{\kern0pt}}\ \isabound{r}\ {\isasymlongrightarrow}\ \isavar{M}\ \isabound{e}\ \isabound{c}\ \isabound{r}{\isacharparenright}{\kern0pt}{\isacharparenright}{\kern0pt}\ {\isasymand}\ {\isacharparenleft}{\kern0pt}{\isasymforall}\isabound{c}\ \isabound{c{\isacharprime}{\kern0pt}}\ \isabound{e}\ \isabound{r}{\isachardot}{\kern0pt}\ \isavar{HS}\ \isabound{c}\ \isabound{c{\isacharprime}{\kern0pt}}\ {\isasymlongrightarrow}\ \isavar{M}\ \isabound{e}\ \isabound{c}\ \isabound{r}\ {\isasymlongrightarrow}\ \isavar{M}\ \isabound{e}\ \isabound{c{\isacharprime}{\kern0pt}}\ \isabound{r}{\isacharparenright}{\kern0pt}\ {\isasymand}\ {\isacharparenleft}{\kern0pt}{\isasymforall}\isabound{e}\ \isabound{u}\ \isabound{n}\ \isabound{u{\isacharprime}{\kern0pt}}\ \isabound{{\isasymsigma}}\ \isabound{i}\ \isabound{p}\ \isabound{r}{\isachardot}{\kern0pt}\ \isavar{M}\ \isabound{e}\ \isabound{u}\ \isabound{n}\ {\isasymlongrightarrow}\ \isavar{M}\ \isabound{e}\ \isabound{u{\isacharprime}{\kern0pt}}\ \isabound{n}\ {\isasymlongrightarrow}\ \isavar{M}\ \isabound{e}\ {\isacharparenleft}{\kern0pt}\isabound{{\isasymsigma}}{\isacharparenleft}{\kern0pt}\isabound{i}\ {\isacharcolon}{\kern0pt}{\isacharequal}{\kern0pt}\ \isabound{u}{\isacharparenright}{\kern0pt}\ {\isasymdownharpoonleft}\ \isabound{p}{\isacharparenright}{\kern0pt}\ \isabound{r}\ {\isasymlongrightarrow}\ \isavar{M}\ \isabound{e}\ {\isacharparenleft}{\kern0pt}\isabound{{\isasymsigma}}{\isacharparenleft}{\kern0pt}\isabound{i}\ {\isacharcolon}{\kern0pt}{\isacharequal}{\kern0pt}\ \isabound{u{\isacharprime}{\kern0pt}}{\isacharparenright}{\kern0pt}\ {\isasymdownharpoonleft}\ \isabound{p}{\isacharparenright}{\kern0pt}\ \isabound{r}{\isacharparenright}{\kern0pt}\ {\isasymand}\ {\isacharparenleft}{\kern0pt}{\isasymforall}\isabound{c}\ \isabound{c{\isacharprime}{\kern0pt}}\ \isabound{{\isasymsigma}}{\isachardot}{\kern0pt}\ \isavar{HS}\ \isabound{c}\ \isabound{c{\isacharprime}{\kern0pt}}\ {\isasymlongrightarrow}\ {\isacharparenleft}{\kern0pt}{\isasymforall}\isabound{v}{\isachardot}{\kern0pt}\ \isavar{W}\ {\isacharparenleft}{\kern0pt}\isabound{{\isasymsigma}}\ \isabound{v}{\isacharparenright}{\kern0pt}{\isacharparenright}{\kern0pt}\ {\isasymlongrightarrow}\ \isavar{HS}\ {\isacharparenleft}{\kern0pt}\isabound{{\isasymsigma}}\ {\isasymdownharpoonleft}\ \isabound{c}{\isacharparenright}{\kern0pt}\ {\isacharparenleft}{\kern0pt}\isabound{{\isasymsigma}}\ {\isasymdownharpoonleft}\ \isabound{c{\isacharprime}{\kern0pt}}{\isacharparenright}{\kern0pt}{\isacharparenright}{\kern0pt}}%
}%
\SNIP{Hybrids-Paper-Statements:thm:gset-sigW-def-0}{%
\isakeywordONE{thm}\isamarkupfalse%
\ gset{\isacharunderscore}{\kern0pt}sigW{\isacharunderscore}{\kern0pt}def%
\isanewline%
}%
\SNIP{Hybrids-Paper-Statements:thm:gset-sigW-def-1}{%
\isa{\isaconst{gset{\isacharunderscore}{\kern0pt}sigW}\ \isavar{sS}\ \isavar{sEq}\ \isavar{sMem}\ \isavar{sAll}\ \isavar{W}\ \isavar{HS}\ {\isasymequiv}\ \isaconst{gsig}\ \isavar{W}\ \isavar{HS}\ {\isasymand}\ \isaconst{gset{\isacharunderscore}{\kern0pt}sigW{\isacharunderscore}{\kern0pt}axioms}\ \isavar{sS}\ \isavar{sEq}\ \isavar{sMem}\ \isavar{sAll}\ \isavar{W}}%
}%
\SNIP{Hybrids-Paper-Statements:thm:gset-sigW-axioms-def-0}{%
\isakeywordONE{thm}\isamarkupfalse%
\ gset{\isacharunderscore}{\kern0pt}sigW{\isacharunderscore}{\kern0pt}axioms{\isacharunderscore}{\kern0pt}def%
\isanewline%
}%
\SNIP{Hybrids-Paper-Statements:thm:gset-sigW-axioms-def-1}{%
\isa{\isaconst{gset{\isacharunderscore}{\kern0pt}sigW{\isacharunderscore}{\kern0pt}axioms}\ \isavar{sS}\ \isavar{sEq}\ \isavar{sMem}\ \isavar{sAll}\ \isavar{W}\ {\isasymequiv}\ {\isacharparenleft}{\kern0pt}{\isacharparenleft}{\kern0pt}{\isacharparenleft}{\kern0pt}{\isasymforall}\isabound{g}\ \isabound{a}{\isachardot}{\kern0pt}\ \isabound{g}\ {\isasymdownharpoonleft}\ \isavar{sS}\ \isabound{a}\ {\isacharequal}{\kern0pt}\ \isavar{sS}\ {\isacharparenleft}{\kern0pt}\isabound{g}\ {\isasymdownharpoonleft}\ \isabound{a}{\isacharparenright}{\kern0pt}{\isacharparenright}{\kern0pt}\ {\isasymand}\ {\isacharparenleft}{\kern0pt}{\isasymforall}\isabound{g}\ \isabound{a}\ \isabound{b}{\isachardot}{\kern0pt}\ \isabound{g}\ {\isasymdownharpoonleft}\ \isavar{sEq}\ \isabound{a}\ \isabound{b}\ {\isacharequal}{\kern0pt}\ \isavar{sEq}\ {\isacharparenleft}{\kern0pt}\isabound{g}\ {\isasymdownharpoonleft}\ \isabound{a}{\isacharparenright}{\kern0pt}\ {\isacharparenleft}{\kern0pt}\isabound{g}\ {\isasymdownharpoonleft}\ \isabound{b}{\isacharparenright}{\kern0pt}{\isacharparenright}{\kern0pt}{\isacharparenright}{\kern0pt}\ {\isasymand}\ {\isacharparenleft}{\kern0pt}{\isasymforall}\isabound{g}\ \isabound{x}\ \isabound{a}{\isachardot}{\kern0pt}\ \isabound{g}\ {\isasymdownharpoonleft}\ \isavar{sMem}\ \isabound{x}\ \isabound{a}\ {\isacharequal}{\kern0pt}\ \isavar{sMem}\ {\isacharparenleft}{\kern0pt}\isabound{g}\ {\isasymdownharpoonleft}\ \isabound{x}{\isacharparenright}{\kern0pt}\ {\isacharparenleft}{\kern0pt}\isabound{g}\ {\isasymdownharpoonleft}\ \isabound{a}{\isacharparenright}{\kern0pt}{\isacharparenright}{\kern0pt}\ {\isasymand}\ {\isacharparenleft}{\kern0pt}{\isasymforall}\isabound{g}\ \isabound{f}{\isachardot}{\kern0pt}\ \isabound{g}\ {\isasymdownharpoonleft}\ \isavar{sAll}\ \isabound{f}\ {\isacharequal}{\kern0pt}\ \isavar{sAll}\ {\isacharparenleft}{\kern0pt}\isabound{g}\ {\isasymdownharpoonleft}\ \isabound{f}{\isacharparenright}{\kern0pt}{\isacharparenright}{\kern0pt}{\isacharparenright}{\kern0pt}\ {\isasymand}\ {\isacharparenleft}{\kern0pt}{\isacharparenleft}{\kern0pt}{\isasymforall}\isabound{a}{\isachardot}{\kern0pt}\ \isavar{W}\ {\isacharparenleft}{\kern0pt}\isavar{sS}\ \isabound{a}{\isacharparenright}{\kern0pt}\ {\isacharequal}{\kern0pt}\ \isavar{W}\ \isabound{a}{\isacharparenright}{\kern0pt}\ {\isasymand}\ {\isacharparenleft}{\kern0pt}{\isasymforall}\isabound{a}\ \isabound{b}{\isachardot}{\kern0pt}\ \isavar{W}\ {\isacharparenleft}{\kern0pt}\isavar{sEq}\ \isabound{a}\ \isabound{b}{\isacharparenright}{\kern0pt}\ {\isacharequal}{\kern0pt}\ {\isacharparenleft}{\kern0pt}\isavar{W}\ \isabound{a}\ {\isasymand}\ \isavar{W}\ \isabound{b}{\isacharparenright}{\kern0pt}{\isacharparenright}{\kern0pt}{\isacharparenright}{\kern0pt}\ {\isasymand}\ {\isacharparenleft}{\kern0pt}{\isasymforall}\isabound{x}\ \isabound{a}{\isachardot}{\kern0pt}\ \isavar{W}\ {\isacharparenleft}{\kern0pt}\isavar{sMem}\ \isabound{x}\ \isabound{a}{\isacharparenright}{\kern0pt}\ {\isacharequal}{\kern0pt}\ {\isacharparenleft}{\kern0pt}\isavar{W}\ \isabound{x}\ {\isasymand}\ \isavar{W}\ \isabound{a}{\isacharparenright}{\kern0pt}{\isacharparenright}{\kern0pt}\ {\isasymand}\ {\isacharparenleft}{\kern0pt}{\isasymforall}\isabound{f}{\isachardot}{\kern0pt}\ \isavar{W}\ {\isacharparenleft}{\kern0pt}\isavar{sAll}\ \isabound{f}{\isacharparenright}{\kern0pt}\ {\isacharequal}{\kern0pt}\ \isavar{W}\ \isabound{f}{\isacharparenright}{\kern0pt}}%
}%
\SNIP{Hybrids-Paper-Statements:thm:omega-model-def-0}{%
\isakeywordONE{thm}\isamarkupfalse%
\ omega{\isacharunderscore}{\kern0pt}model{\isacharunderscore}{\kern0pt}def%
\isanewline%
}%
\SNIP{Hybrids-Paper-Statements:thm:omega-model-def-1}{%
\isa{\isaconst{omega{\isacharunderscore}{\kern0pt}model}\ \isavar{M}\ {\isasymequiv}\ {\isacharparenleft}{\kern0pt}{\isacharparenleft}{\kern0pt}{\isacharparenleft}{\kern0pt}{\isacharparenleft}{\kern0pt}{\isasymforall}\isabound{t}\ \isabound{r}\ \isabound{r{\isacharprime}{\kern0pt}}{\isachardot}{\kern0pt}\ \isavar{M}\ \isabound{t}\ \isabound{r}\ {\isasymlongrightarrow}\ \isavar{M}\ \isabound{t}\ \isabound{r{\isacharprime}{\kern0pt}}\ {\isasymlongrightarrow}\ \isabound{r{\isacharprime}{\kern0pt}}\ {\isacharequal}{\kern0pt}\ \isabound{r}{\isacharparenright}{\kern0pt}\ {\isasymand}\ {\isacharparenleft}{\kern0pt}{\isasymforall}\isabound{r}{\isachardot}{\kern0pt}\ \isavar{M}\ \isaconst{rga{\isachardot}{\kern0pt}trm{\isadigit{0}}}\ \isabound{r}\ {\isasymlongrightarrow}\ \isabound{r}\ {\isacharequal}{\kern0pt}\ {\isadigit{0}}{\isacharparenright}{\kern0pt}\ {\isasymand}\ {\isacharparenleft}{\kern0pt}{\isasymforall}\isabound{a}\ \isabound{r}{\isachardot}{\kern0pt}\ \isavar{M}\ {\isacharparenleft}{\kern0pt}\isaconst{rga{\isachardot}{\kern0pt}trmSuc}\ \isabound{a}{\isacharparenright}{\kern0pt}\ \isabound{r}\ {\isasymlongrightarrow}\ {\isacharparenleft}{\kern0pt}{\isasymexists}\isabound{ra}{\isachardot}{\kern0pt}\ \isabound{r}\ {\isacharequal}{\kern0pt}\ \isaconst{Suc}\ \isabound{ra}\ {\isasymand}\ \isavar{M}\ \isabound{a}\ \isabound{ra}{\isacharparenright}{\kern0pt}{\isacharparenright}{\kern0pt}{\isacharparenright}{\kern0pt}\ {\isasymand}\ {\isacharparenleft}{\kern0pt}{\isasymforall}\isabound{a}\ \isabound{b}\ \isabound{r}{\isachardot}{\kern0pt}\ \isavar{M}\ {\isacharparenleft}{\kern0pt}\isaconst{rga{\isachardot}{\kern0pt}trmEq}\ \isabound{a}\ \isabound{b}{\isacharparenright}{\kern0pt}\ \isabound{r}\ {\isasymlongrightarrow}\ {\isacharparenleft}{\kern0pt}{\isasymexists}\isabound{na}\ \isabound{nb}{\isachardot}{\kern0pt}\ \isavar{M}\ \isabound{a}\ \isabound{na}\ {\isasymand}\ \isavar{M}\ \isabound{b}\ \isabound{nb}\ {\isasymand}\ \isabound{r}\ {\isacharequal}{\kern0pt}\ {\isasymlbrace}\isabound{na}\ {\isacharequal}{\kern0pt}\ \isabound{nb}{\isasymrbrace}{\isacharparenright}{\kern0pt}{\isacharparenright}{\kern0pt}\ {\isasymand}\ {\isacharparenleft}{\kern0pt}{\isasymforall}\isabound{a}\ \isabound{r}{\isachardot}{\kern0pt}\ \isavar{M}\ {\isacharparenleft}{\kern0pt}\isaconst{rga{\isachardot}{\kern0pt}trmNeg}\ \isabound{a}{\isacharparenright}{\kern0pt}\ \isabound{r}\ {\isasymlongrightarrow}\ {\isacharparenleft}{\kern0pt}{\isasymexists}\isabound{b}{\isachardot}{\kern0pt}\ \isavar{M}\ \isabound{a}\ {\isasymlbrace}\isabound{b}{\isasymrbrace}\ {\isasymand}\ \isabound{r}\ {\isacharequal}{\kern0pt}\ {\isasymlbrace}{\isasymnot}\ \isabound{b}{\isasymrbrace}{\isacharparenright}{\kern0pt}{\isacharparenright}{\kern0pt}\ {\isasymand}\ {\isacharparenleft}{\kern0pt}{\isasymforall}\isabound{a}\ \isabound{b}\ \isabound{r}{\isachardot}{\kern0pt}\ \isavar{M}\ {\isacharparenleft}{\kern0pt}\isaconst{rga{\isachardot}{\kern0pt}trmOr}\ \isabound{a}\ \isabound{b}{\isacharparenright}{\kern0pt}\ \isabound{r}\ {\isasymlongrightarrow}\ \isavar{M}\ \isabound{a}\ {\isasymlbrace}\isaconst{True}{\isasymrbrace}\ {\isasymand}\ \isabound{r}\ {\isacharequal}{\kern0pt}\ {\isasymlbrace}\isaconst{True}{\isasymrbrace}\ {\isasymor}\ \isavar{M}\ \isabound{b}\ {\isasymlbrace}\isaconst{True}{\isasymrbrace}\ {\isasymand}\ \isabound{r}\ {\isacharequal}{\kern0pt}\ {\isasymlbrace}\isaconst{True}{\isasymrbrace}\ {\isasymor}\ \isavar{M}\ \isabound{a}\ {\isasymlbrace}\isaconst{False}{\isasymrbrace}\ {\isasymand}\ \isavar{M}\ \isabound{b}\ {\isasymlbrace}\isaconst{False}{\isasymrbrace}\ {\isasymand}\ \isabound{r}\ {\isacharequal}{\kern0pt}\ {\isasymlbrace}\isaconst{False}{\isasymrbrace}{\isacharparenright}{\kern0pt}{\isacharparenright}{\kern0pt}\ {\isasymand}\ {\isacharparenleft}{\kern0pt}{\isacharparenleft}{\kern0pt}{\isasymforall}\isabound{r}{\isachardot}{\kern0pt}\ {\isasymnot}\ \isavar{M}\ \isaconst{rga{\isachardot}{\kern0pt}trmBot}\ \isabound{r}{\isacharparenright}{\kern0pt}\ {\isasymand}\ \isavar{M}\ \isaconst{rga{\isachardot}{\kern0pt}trm{\isadigit{0}}}\ {\isadigit{0}}\ {\isasymand}\ {\isacharparenleft}{\kern0pt}{\isasymforall}\isabound{a}\ \isabound{ra}{\isachardot}{\kern0pt}\ \isavar{M}\ \isabound{a}\ \isabound{ra}\ {\isasymlongrightarrow}\ \isavar{M}\ {\isacharparenleft}{\kern0pt}\isaconst{rga{\isachardot}{\kern0pt}trmSuc}\ \isabound{a}{\isacharparenright}{\kern0pt}\ {\isacharparenleft}{\kern0pt}\isaconst{Suc}\ \isabound{ra}{\isacharparenright}{\kern0pt}{\isacharparenright}{\kern0pt}{\isacharparenright}{\kern0pt}\ {\isasymand}\ {\isacharparenleft}{\kern0pt}{\isasymforall}\isabound{a}\ \isabound{na}\ \isabound{b}\ \isabound{nb}{\isachardot}{\kern0pt}\ \isavar{M}\ \isabound{a}\ \isabound{na}\ {\isasymlongrightarrow}\ \isavar{M}\ \isabound{b}\ \isabound{nb}\ {\isasymlongrightarrow}\ \isavar{M}\ {\isacharparenleft}{\kern0pt}\isaconst{rga{\isachardot}{\kern0pt}trmEq}\ \isabound{a}\ \isabound{b}{\isacharparenright}{\kern0pt}\ {\isasymlbrace}\isabound{na}\ {\isacharequal}{\kern0pt}\ \isabound{nb}{\isasymrbrace}{\isacharparenright}{\kern0pt}\ {\isasymand}\ {\isacharparenleft}{\kern0pt}{\isasymforall}\isabound{a}{\isachardot}{\kern0pt}\ \isavar{M}\ \isabound{a}\ {\isasymlbrace}\isaconst{False}{\isasymrbrace}\ {\isasymlongrightarrow}\ \isavar{M}\ {\isacharparenleft}{\kern0pt}\isaconst{rga{\isachardot}{\kern0pt}trmNeg}\ \isabound{a}{\isacharparenright}{\kern0pt}\ {\isasymlbrace}\isaconst{True}{\isasymrbrace}{\isacharparenright}{\kern0pt}\ {\isasymand}\ {\isacharparenleft}{\kern0pt}{\isasymforall}\isabound{a}{\isachardot}{\kern0pt}\ \isavar{M}\ \isabound{a}\ {\isasymlbrace}\isaconst{True}{\isasymrbrace}\ {\isasymlongrightarrow}\ \isavar{M}\ {\isacharparenleft}{\kern0pt}\isaconst{rga{\isachardot}{\kern0pt}trmNeg}\ \isabound{a}{\isacharparenright}{\kern0pt}\ {\isasymlbrace}\isaconst{False}{\isasymrbrace}{\isacharparenright}{\kern0pt}{\isacharparenright}{\kern0pt}\ {\isasymand}\ {\isacharparenleft}{\kern0pt}{\isacharparenleft}{\kern0pt}{\isacharparenleft}{\kern0pt}{\isasymforall}\isabound{a}\ \isabound{b}{\isachardot}{\kern0pt}\ \isavar{M}\ \isabound{a}\ {\isasymlbrace}\isaconst{True}{\isasymrbrace}\ {\isasymlongrightarrow}\ \isavar{M}\ {\isacharparenleft}{\kern0pt}\isaconst{rga{\isachardot}{\kern0pt}trmOr}\ \isabound{a}\ \isabound{b}{\isacharparenright}{\kern0pt}\ {\isasymlbrace}\isaconst{True}{\isasymrbrace}{\isacharparenright}{\kern0pt}\ {\isasymand}\ {\isacharparenleft}{\kern0pt}{\isasymforall}\isabound{b}\ \isabound{a}{\isachardot}{\kern0pt}\ \isavar{M}\ \isabound{b}\ {\isasymlbrace}\isaconst{True}{\isasymrbrace}\ {\isasymlongrightarrow}\ \isavar{M}\ {\isacharparenleft}{\kern0pt}\isaconst{rga{\isachardot}{\kern0pt}trmOr}\ \isabound{a}\ \isabound{b}{\isacharparenright}{\kern0pt}\ {\isasymlbrace}\isaconst{True}{\isasymrbrace}{\isacharparenright}{\kern0pt}\ {\isasymand}\ {\isacharparenleft}{\kern0pt}{\isasymforall}\isabound{a}\ \isabound{b}{\isachardot}{\kern0pt}\ \isavar{M}\ \isabound{a}\ {\isasymlbrace}\isaconst{False}{\isasymrbrace}\ {\isasymlongrightarrow}\ \isavar{M}\ \isabound{b}\ {\isasymlbrace}\isaconst{False}{\isasymrbrace}\ {\isasymlongrightarrow}\ \isavar{M}\ {\isacharparenleft}{\kern0pt}\isaconst{rga{\isachardot}{\kern0pt}trmOr}\ \isabound{a}\ \isabound{b}{\isacharparenright}{\kern0pt}\ {\isasymlbrace}\isaconst{False}{\isasymrbrace}{\isacharparenright}{\kern0pt}{\isacharparenright}{\kern0pt}\ {\isasymand}\ {\isacharparenleft}{\kern0pt}{\isasymforall}\isabound{u}{\isachardot}{\kern0pt}\ {\isacharparenleft}{\kern0pt}{\isasymforall}\isabound{n}{\isachardot}{\kern0pt}\ \isavar{M}\ {\isacharparenleft}{\kern0pt}\isaconst{rga{\isachardot}{\kern0pt}trmApp}\ \isabound{u}\ {\isacharparenleft}{\kern0pt}\isaconst{rga{\isachardot}{\kern0pt}trm{\isacharunderscore}{\kern0pt}num}\ \isabound{n}{\isacharparenright}{\kern0pt}{\isacharparenright}{\kern0pt}\ {\isasymlbrace}\isaconst{True}{\isasymrbrace}{\isacharparenright}{\kern0pt}\ {\isasymlongrightarrow}\ \isavar{M}\ {\isacharparenleft}{\kern0pt}\isaconst{rga{\isachardot}{\kern0pt}trmApp}\ \isactrlbold A\ \isabound{u}{\isacharparenright}{\kern0pt}\ {\isasymlbrace}\isaconst{True}{\isasymrbrace}{\isacharparenright}{\kern0pt}\ {\isasymand}\ {\isacharparenleft}{\kern0pt}{\isasymforall}\isabound{u}\ \isabound{i}{\isachardot}{\kern0pt}\ \isavar{M}\ {\isacharparenleft}{\kern0pt}\isaconst{rga{\isachardot}{\kern0pt}trmApp}\ \isabound{u}\ {\isacharparenleft}{\kern0pt}\isaconst{rga{\isachardot}{\kern0pt}trm{\isacharunderscore}{\kern0pt}num}\ \isabound{i}{\isacharparenright}{\kern0pt}{\isacharparenright}{\kern0pt}\ {\isasymlbrace}\isaconst{False}{\isasymrbrace}\ {\isasymlongrightarrow}\ \isavar{M}\ {\isacharparenleft}{\kern0pt}\isaconst{rga{\isachardot}{\kern0pt}trmApp}\ \isactrlbold A\ \isabound{u}{\isacharparenright}{\kern0pt}\ {\isasymlbrace}\isaconst{False}{\isasymrbrace}{\isacharparenright}{\kern0pt}\ {\isasymand}\ {\isacharparenleft}{\kern0pt}{\isasymforall}\isabound{u}\ \isabound{r}{\isachardot}{\kern0pt}\ \isavar{M}\ {\isacharparenleft}{\kern0pt}\isaconst{rga{\isachardot}{\kern0pt}trmApp}\ \isactrlbold A\ \isabound{u}{\isacharparenright}{\kern0pt}\ \isabound{r}\ {\isasymlongrightarrow}\ \isabound{r}\ {\isacharequal}{\kern0pt}\ {\isasymlbrace}\isaconst{True}{\isasymrbrace}\ {\isasymand}\ {\isacharparenleft}{\kern0pt}{\isasymforall}\isabound{n}{\isachardot}{\kern0pt}\ \isavar{M}\ {\isacharparenleft}{\kern0pt}\isaconst{rga{\isachardot}{\kern0pt}trmApp}\ \isabound{u}\ {\isacharparenleft}{\kern0pt}\isaconst{rga{\isachardot}{\kern0pt}trm{\isacharunderscore}{\kern0pt}num}\ \isabound{n}{\isacharparenright}{\kern0pt}{\isacharparenright}{\kern0pt}\ {\isasymlbrace}\isaconst{True}{\isasymrbrace}{\isacharparenright}{\kern0pt}\ {\isasymor}\ \isabound{r}\ {\isacharequal}{\kern0pt}\ {\isasymlbrace}\isaconst{False}{\isasymrbrace}\ {\isasymand}\ {\isacharparenleft}{\kern0pt}{\isasymexists}\isabound{i}{\isachardot}{\kern0pt}\ \isavar{M}\ {\isacharparenleft}{\kern0pt}\isaconst{rga{\isachardot}{\kern0pt}trmApp}\ \isabound{u}\ {\isacharparenleft}{\kern0pt}\isaconst{rga{\isachardot}{\kern0pt}trm{\isacharunderscore}{\kern0pt}num}\ \isabound{i}{\isacharparenright}{\kern0pt}{\isacharparenright}{\kern0pt}\ {\isasymlbrace}\isaconst{False}{\isasymrbrace}{\isacharparenright}{\kern0pt}{\isacharparenright}{\kern0pt}{\isacharparenright}{\kern0pt}\ {\isasymand}\ {\isacharparenleft}{\kern0pt}{\isacharparenleft}{\kern0pt}{\isasymforall}\isabound{m}\ \isabound{k}\ \isabound{h}\ \isabound{g}\ \isabound{r}{\isachardot}{\kern0pt}\ \isavar{M}\ \isabound{m}\ {\isacharparenleft}{\kern0pt}\isaconst{Suc}\ \isabound{k}{\isacharparenright}{\kern0pt}\ {\isasymlongrightarrow}\ \isavar{M}\ {\isacharparenleft}{\kern0pt}\isaconst{rga{\isachardot}{\kern0pt}trmApp}\ {\isacharparenleft}{\kern0pt}\isaconst{rga{\isachardot}{\kern0pt}trmApp}\ \isabound{h}\ {\isacharparenleft}{\kern0pt}\isaconst{rga{\isachardot}{\kern0pt}trm{\isacharunderscore}{\kern0pt}num}\ \isabound{k}{\isacharparenright}{\kern0pt}{\isacharparenright}{\kern0pt}\ {\isacharparenleft}{\kern0pt}\isaconst{rga{\isachardot}{\kern0pt}trmApp}\ {\isacharparenleft}{\kern0pt}\isaconst{rga{\isachardot}{\kern0pt}trmApp}\ {\isacharparenleft}{\kern0pt}\isaconst{rga{\isachardot}{\kern0pt}trmApp}\ \isactrlbold R\ \isabound{g}{\isacharparenright}{\kern0pt}\ \isabound{h}{\isacharparenright}{\kern0pt}\ {\isacharparenleft}{\kern0pt}\isaconst{rga{\isachardot}{\kern0pt}trm{\isacharunderscore}{\kern0pt}num}\ \isabound{k}{\isacharparenright}{\kern0pt}{\isacharparenright}{\kern0pt}{\isacharparenright}{\kern0pt}\ \isabound{r}\ {\isasymlongrightarrow}\ \isavar{M}\ {\isacharparenleft}{\kern0pt}\isaconst{rga{\isachardot}{\kern0pt}trmApp}\ {\isacharparenleft}{\kern0pt}\isaconst{rga{\isachardot}{\kern0pt}trmApp}\ {\isacharparenleft}{\kern0pt}\isaconst{rga{\isachardot}{\kern0pt}trmApp}\ \isactrlbold R\ \isabound{g}{\isacharparenright}{\kern0pt}\ \isabound{h}{\isacharparenright}{\kern0pt}\ \isabound{m}{\isacharparenright}{\kern0pt}\ \isabound{r}{\isacharparenright}{\kern0pt}\ {\isasymand}\ {\isacharparenleft}{\kern0pt}{\isasymforall}\isabound{d}\ \isabound{u}\ \isabound{r}{\isachardot}{\kern0pt}\ \isavar{M}\ {\isacharparenleft}{\kern0pt}\isaconst{rga{\isachardot}{\kern0pt}trmApp}\ {\isacharparenleft}{\kern0pt}\isactrlbold {\isasymlambda}\isabound{d}{\isacharparenright}{\kern0pt}\ \isabound{u}{\isacharparenright}{\kern0pt}\ \isabound{r}\ {\isacharequal}{\kern0pt}\ \isavar{M}\ {\isacharparenleft}{\kern0pt}\isaconst{rga{\isachardot}{\kern0pt}bsub}\ \isabound{u}\ \isabound{d}{\isacharparenright}{\kern0pt}\ \isabound{r}{\isacharparenright}{\kern0pt}\ {\isasymand}\ {\isacharparenleft}{\kern0pt}{\isasymforall}\isabound{c}\ \isabound{c{\isacharprime}{\kern0pt}}\ \isabound{r}{\isachardot}{\kern0pt}\ \isaconst{rga{\isachardot}{\kern0pt}hstep}\ \isabound{c}\ \isabound{c{\isacharprime}{\kern0pt}}\ {\isasymlongrightarrow}\ \isavar{M}\ \isabound{c{\isacharprime}{\kern0pt}}\ \isabound{r}\ {\isasymlongrightarrow}\ \isavar{M}\ \isabound{c}\ \isabound{r}{\isacharparenright}{\kern0pt}{\isacharparenright}{\kern0pt}\ {\isasymand}\ {\isacharparenleft}{\kern0pt}{\isasymforall}\isabound{c}\ \isabound{c{\isacharprime}{\kern0pt}}\ \isabound{r}{\isachardot}{\kern0pt}\ \isaconst{rga{\isachardot}{\kern0pt}hstep}\ \isabound{c}\ \isabound{c{\isacharprime}{\kern0pt}}\ {\isasymlongrightarrow}\ \isavar{M}\ \isabound{c}\ \isabound{r}\ {\isasymlongrightarrow}\ \isavar{M}\ \isabound{c{\isacharprime}{\kern0pt}}\ \isabound{r}{\isacharparenright}{\kern0pt}\ {\isasymand}\ {\isacharparenleft}{\kern0pt}{\isasymforall}\isabound{{\isasymsigma}}\ \isabound{{\isasymsigma}{\isacharprime}{\kern0pt}}\ \isabound{p}\ \isabound{r}{\isachardot}{\kern0pt}\ \isaconst{rga{\isachardot}{\kern0pt}wsubf}\ \isabound{{\isasymsigma}}\ {\isasymlongrightarrow}\ \isaconst{rga{\isachardot}{\kern0pt}wsubf}\ \isabound{{\isasymsigma}{\isacharprime}{\kern0pt}}\ {\isasymlongrightarrow}\ {\isacharparenleft}{\kern0pt}{\isasymforall}\isabound{v}{\isachardot}{\kern0pt}\ \isabound{{\isasymsigma}}\ \isabound{v}\ {\isacharequal}{\kern0pt}\ \isabound{{\isasymsigma}{\isacharprime}{\kern0pt}}\ \isabound{v}\ {\isasymor}\ {\isacharparenleft}{\kern0pt}{\isasymexists}\isabound{n}{\isachardot}{\kern0pt}\ \isavar{M}\ {\isacharparenleft}{\kern0pt}\isabound{{\isasymsigma}}\ \isabound{v}{\isacharparenright}{\kern0pt}\ \isabound{n}\ {\isasymand}\ \isavar{M}\ {\isacharparenleft}{\kern0pt}\isabound{{\isasymsigma}{\isacharprime}{\kern0pt}}\ \isabound{v}{\isacharparenright}{\kern0pt}\ \isabound{n}{\isacharparenright}{\kern0pt}{\isacharparenright}{\kern0pt}\ {\isasymlongrightarrow}\ \isavar{M}\ {\isacharparenleft}{\kern0pt}\isabound{{\isasymsigma}}\ {\isasymdownharpoonleft}\ \isabound{p}{\isacharparenright}{\kern0pt}\ \isabound{r}\ {\isasymlongrightarrow}\ \isavar{M}\ {\isacharparenleft}{\kern0pt}\isabound{{\isasymsigma}{\isacharprime}{\kern0pt}}\ {\isasymdownharpoonleft}\ \isabound{p}{\isacharparenright}{\kern0pt}\ \isabound{r}{\isacharparenright}{\kern0pt}\ {\isasymand}\ {\isacharparenleft}{\kern0pt}{\isasymforall}\isabound{u}\ \isabound{u{\isacharprime}{\kern0pt}}\ \isabound{n}\ \isabound{b}\ \isabound{r}{\isachardot}{\kern0pt}\ \isaconst{rga{\isachardot}{\kern0pt}wft}\ \isabound{u}\ {\isasymlongrightarrow}\ \isaconst{rga{\isachardot}{\kern0pt}wft}\ \isabound{u{\isacharprime}{\kern0pt}}\ {\isasymlongrightarrow}\ \isavar{M}\ \isabound{u}\ \isabound{n}\ {\isasymlongrightarrow}\ \isavar{M}\ \isabound{u{\isacharprime}{\kern0pt}}\ \isabound{n}\ {\isasymlongrightarrow}\ \isavar{M}\ {\isacharparenleft}{\kern0pt}\isaconst{rga{\isachardot}{\kern0pt}bsub}\ \isabound{u}\ \isabound{b}{\isacharparenright}{\kern0pt}\ \isabound{r}\ {\isasymlongrightarrow}\ \isavar{M}\ {\isacharparenleft}{\kern0pt}\isaconst{rga{\isachardot}{\kern0pt}bsub}\ \isabound{u{\isacharprime}{\kern0pt}}\ \isabound{b}{\isacharparenright}{\kern0pt}\ \isabound{r}{\isacharparenright}{\kern0pt}}%
}%
\SNIP{Hybrids-Paper-Statements:thm:gzcm-lfp-def-0}{%
\isakeywordONE{thm}\isamarkupfalse%
\ gzcm{\isacharunderscore}{\kern0pt}lfp{\isacharunderscore}{\kern0pt}def%
\isanewline%
}%
\SNIP{Hybrids-Paper-Statements:thm:gzcm-lfp-def-1}{%
\isa{\isaconst{gzcm{\isacharunderscore}{\kern0pt}lfp}\ \isavar{mem}\ \isavar{memp}\ \isavar{mpair}\ \isavar{muni}\ \isavar{mpow}\ \isavar{mrep}\ \isavar{msep}\ \isavar{momg}\ \isavar{mch}\ \isavar{gzh}\ \isavar{gzv}\ \isavar{ClsE}\ {\isasymequiv}\ \isaconst{gz{\isacharunderscore}{\kern0pt}fp}\ \isavar{mem}\ \isavar{memp}\ \isavar{mpair}\ \isavar{muni}\ \isavar{mpow}\ \isavar{mrep}\ \isavar{msep}\ \isavar{momg}\ \isavar{mch}\ \isavar{gzh}\ \isavar{gzv}\ {\isasymand}\ \isaconst{gzcm{\isacharunderscore}{\kern0pt}lfp{\isacharunderscore}{\kern0pt}axioms}\ \isavar{mem}\ \isavar{memp}\ \isavar{mpair}\ \isavar{muni}\ \isavar{mpow}\ \isavar{mrep}\ \isavar{msep}\ \isavar{momg}\ \isavar{mch}\ \isavar{gzh}\ \isavar{gzv}\ \isavar{ClsE}}%
}%
\SNIP{Hybrids-Paper-Statements:thm:gzcm-lfp-axioms-def-0}{%
\isakeywordONE{thm}\isamarkupfalse%
\ gzcm{\isacharunderscore}{\kern0pt}lfp{\isacharunderscore}{\kern0pt}axioms{\isacharunderscore}{\kern0pt}def%
\isanewline%
}%
\SNIP{Hybrids-Paper-Statements:thm:gzcm-lfp-axioms-def-1}{%
\isa{\isaconst{gzcm{\isacharunderscore}{\kern0pt}lfp{\isacharunderscore}{\kern0pt}axioms}\ \isavar{mem}\ \isavar{memp}\ \isavar{mpair}\ \isavar{muni}\ \isavar{mpow}\ \isavar{mrep}\ \isavar{msep}\ \isavar{momg}\ \isavar{mch}\ \isavar{gzh}\ \isavar{gzv}\ \isavar{ClsE}\ {\isasymequiv}\ {\isacharparenleft}{\kern0pt}{\isacharparenleft}{\kern0pt}{\isasymforall}\isabound{H}\ \isabound{V}\ \isabound{{\isasymrho}}\ \isabound{t}\ \isabound{w}{\isachardot}{\kern0pt}\ \isavar{ClsE}\ \isabound{H}\ \isabound{V}\ {\isasymlongrightarrow}\ {\isacharparenleft}{\kern0pt}{\isasymforall}\isabound{{\isasymrho}}\ \isabound{t}\ \isabound{w}{\isachardot}{\kern0pt}\ \isaconst{gzf{\isacharunderscore}{\kern0pt}frm{\isachardot}{\kern0pt}gzOpH}\ \isabound{H}\ \isabound{V}\ \isabound{{\isasymrho}}\ \isabound{t}\ \isabound{w}\ {\isasymlongrightarrow}\ \isabound{H}\ \isabound{{\isasymrho}}\ \isabound{t}\ \isabound{w}{\isacharparenright}{\kern0pt}\ {\isasymlongrightarrow}\ {\isacharparenleft}{\kern0pt}{\isasymforall}\isabound{{\isasymrho}}\ \isabound{t}\ \isabound{r}{\isachardot}{\kern0pt}\ \isaconst{gzf{\isacharunderscore}{\kern0pt}frm{\isachardot}{\kern0pt}gzOpV}\ \isavar{mem}\ \isavar{memp}\ \isavar{mpair}\ \isavar{muni}\ \isavar{mpow}\ \isavar{mrep}\ \isavar{msep}\ \isavar{momg}\ \isavar{mch}\ \isabound{H}\ \isabound{V}\ \isabound{{\isasymrho}}\ \isabound{t}\ \isabound{r}\ {\isasymlongrightarrow}\ \isabound{V}\ \isabound{{\isasymrho}}\ \isabound{t}\ \isabound{r}{\isacharparenright}{\kern0pt}\ {\isasymlongrightarrow}\ \isavar{gzh}\ \isabound{{\isasymrho}}\ \isabound{t}\ \isabound{w}\ {\isasymlongrightarrow}\ \isabound{H}\ \isabound{{\isasymrho}}\ \isabound{t}\ \isabound{w}{\isacharparenright}{\kern0pt}\ {\isasymand}\ {\isacharparenleft}{\kern0pt}{\isasymforall}\isabound{H}\ \isabound{V}\ \isabound{{\isasymrho}}\ \isabound{t}\ \isabound{r}{\isachardot}{\kern0pt}\ \isavar{ClsE}\ \isabound{H}\ \isabound{V}\ {\isasymlongrightarrow}\ {\isacharparenleft}{\kern0pt}{\isasymforall}\isabound{{\isasymrho}}\ \isabound{t}\ \isabound{w}{\isachardot}{\kern0pt}\ \isaconst{gzf{\isacharunderscore}{\kern0pt}frm{\isachardot}{\kern0pt}gzOpH}\ \isabound{H}\ \isabound{V}\ \isabound{{\isasymrho}}\ \isabound{t}\ \isabound{w}\ {\isasymlongrightarrow}\ \isabound{H}\ \isabound{{\isasymrho}}\ \isabound{t}\ \isabound{w}{\isacharparenright}{\kern0pt}\ {\isasymlongrightarrow}\ {\isacharparenleft}{\kern0pt}{\isasymforall}\isabound{{\isasymrho}}\ \isabound{t}\ \isabound{r}{\isachardot}{\kern0pt}\ \isaconst{gzf{\isacharunderscore}{\kern0pt}frm{\isachardot}{\kern0pt}gzOpV}\ \isavar{mem}\ \isavar{memp}\ \isavar{mpair}\ \isavar{muni}\ \isavar{mpow}\ \isavar{mrep}\ \isavar{msep}\ \isavar{momg}\ \isavar{mch}\ \isabound{H}\ \isabound{V}\ \isabound{{\isasymrho}}\ \isabound{t}\ \isabound{r}\ {\isasymlongrightarrow}\ \isabound{V}\ \isabound{{\isasymrho}}\ \isabound{t}\ \isabound{r}{\isacharparenright}{\kern0pt}\ {\isasymlongrightarrow}\ \isavar{gzv}\ \isabound{{\isasymrho}}\ \isabound{t}\ \isabound{r}\ {\isasymlongrightarrow}\ \isabound{V}\ \isabound{{\isasymrho}}\ \isabound{t}\ \isabound{r}{\isacharparenright}{\kern0pt}\ {\isasymand}\ \isavar{ClsE}\ {\isacharparenleft}{\kern0pt}{\isasymlambda}\isabound{{\isasymrho}}\ \isabound{t}\ \isabound{w}{\isachardot}{\kern0pt}\ \isavar{gzh}\ \isabound{{\isasymrho}}\ \isabound{t}\ \isabound{w}\ {\isasymand}\ {\isacharparenleft}{\kern0pt}{\isasymforall}\isabound{w{\isacharprime}{\kern0pt}}{\isachardot}{\kern0pt}\ \isavar{gzh}\ \isabound{{\isasymrho}}\ \isabound{t}\ \isabound{w{\isacharprime}{\kern0pt}}\ {\isasymlongrightarrow}\ \isabound{w{\isacharprime}{\kern0pt}}\ {\isacharequal}{\kern0pt}\ \isabound{w}{\isacharparenright}{\kern0pt}\ {\isasymand}\ {\isacharparenleft}{\kern0pt}{\isasymforall}\isabound{r}{\isachardot}{\kern0pt}\ {\isasymnot}\ \isavar{gzv}\ \isabound{{\isasymrho}}\ \isabound{t}\ \isabound{r}{\isacharparenright}{\kern0pt}{\isacharparenright}{\kern0pt}\ {\isacharparenleft}{\kern0pt}{\isasymlambda}\isabound{{\isasymrho}}\ \isabound{t}\ \isabound{r}{\isachardot}{\kern0pt}\ \isavar{gzv}\ \isabound{{\isasymrho}}\ \isabound{t}\ \isabound{r}\ {\isasymand}\ {\isacharparenleft}{\kern0pt}{\isasymforall}\isabound{r{\isacharprime}{\kern0pt}}{\isachardot}{\kern0pt}\ \isavar{gzv}\ \isabound{{\isasymrho}}\ \isabound{t}\ \isabound{r{\isacharprime}{\kern0pt}}\ {\isasymlongrightarrow}\ \isabound{r{\isacharprime}{\kern0pt}}\ {\isacharequal}{\kern0pt}\ \isabound{r}{\isacharparenright}{\kern0pt}\ {\isasymand}\ {\isacharparenleft}{\kern0pt}{\isasymforall}\isabound{w}{\isachardot}{\kern0pt}\ {\isasymnot}\ \isavar{gzh}\ \isabound{{\isasymrho}}\ \isabound{t}\ \isabound{w}{\isacharparenright}{\kern0pt}{\isacharparenright}{\kern0pt}{\isacharparenright}{\kern0pt}\ {\isasymand}\ \isavar{ClsE}\ {\isacharparenleft}{\kern0pt}{\isasymlambda}\isabound{{\isasymrho}}\ \isabound{t}\ \isabound{w}{\isachardot}{\kern0pt}\ \isavar{gzh}\ \isabound{{\isasymrho}}\ \isabound{t}\ \isabound{w}\ {\isasymand}\ {\isacharparenleft}{\kern0pt}{\isasymforall}\isabound{{\isasymsigma}}\ \isabound{{\isasymrho}{\isadigit{0}}}{\isachardot}{\kern0pt}\ \isaconst{gz{\isacharunderscore}{\kern0pt}fp{\isachardot}{\kern0pt}okV}\ \isavar{gzv}\ \isabound{{\isasymsigma}}\ \isabound{{\isasymrho}{\isadigit{0}}}\ \isabound{{\isasymrho}}\ {\isasymlongrightarrow}\ \isavar{gzh}\ \isabound{{\isasymrho}{\isadigit{0}}}\ {\isacharparenleft}{\kern0pt}\isabound{{\isasymsigma}}\ {\isasymdownharpoonleft}\ \isabound{t}{\isacharparenright}{\kern0pt}\ {\isacharparenleft}{\kern0pt}\isaconst{rga{\isachardot}{\kern0pt}xsubf}\ \isabound{{\isasymsigma}}\ \isabound{w}{\isacharparenright}{\kern0pt}{\isacharparenright}{\kern0pt}{\isacharparenright}{\kern0pt}\ {\isacharparenleft}{\kern0pt}{\isasymlambda}\isabound{{\isasymrho}}\ \isabound{t}\ \isabound{r}{\isachardot}{\kern0pt}\ \isavar{gzv}\ \isabound{{\isasymrho}}\ \isabound{t}\ \isabound{r}\ {\isasymand}\ {\isacharparenleft}{\kern0pt}{\isasymforall}\isabound{{\isasymsigma}}\ \isabound{{\isasymrho}{\isadigit{0}}}{\isachardot}{\kern0pt}\ \isaconst{gz{\isacharunderscore}{\kern0pt}fp{\isachardot}{\kern0pt}okV}\ \isavar{gzv}\ \isabound{{\isasymsigma}}\ \isabound{{\isasymrho}{\isadigit{0}}}\ \isabound{{\isasymrho}}\ {\isasymlongrightarrow}\ \isavar{gzv}\ \isabound{{\isasymrho}{\isadigit{0}}}\ {\isacharparenleft}{\kern0pt}\isabound{{\isasymsigma}}\ {\isasymdownharpoonleft}\ \isabound{t}{\isacharparenright}{\kern0pt}\ \isabound{r}{\isacharparenright}{\kern0pt}{\isacharparenright}{\kern0pt}\ {\isasymand}\ \isavar{ClsE}\ {\isacharparenleft}{\kern0pt}{\isasymlambda}\isabound{{\isasymrho}}\ \isabound{t}\ \isabound{w}{\isachardot}{\kern0pt}\ \isavar{gzh}\ \isabound{{\isasymrho}}\ \isabound{t}\ \isabound{w}\ {\isasymand}\ {\isacharparenleft}{\kern0pt}{\isasymforall}\isabound{{\isasymsigma}}\ \isabound{{\isasymrho}{\isadigit{0}}}{\isachardot}{\kern0pt}\ \isaconst{gz{\isacharunderscore}{\kern0pt}fp{\isachardot}{\kern0pt}okR}\ \isabound{{\isasymsigma}}\ \isabound{{\isasymrho}{\isadigit{0}}}\ \isabound{{\isasymrho}}\ {\isasymlongrightarrow}\ \isavar{gzh}\ \isabound{{\isasymrho}{\isadigit{0}}}\ {\isacharparenleft}{\kern0pt}\isabound{{\isasymsigma}}\ {\isasymdownharpoonleft}\ \isabound{t}{\isacharparenright}{\kern0pt}\ {\isacharparenleft}{\kern0pt}\isaconst{rga{\isachardot}{\kern0pt}xsubf}\ \isabound{{\isasymsigma}}\ \isabound{w}{\isacharparenright}{\kern0pt}{\isacharparenright}{\kern0pt}{\isacharparenright}{\kern0pt}\ {\isacharparenleft}{\kern0pt}{\isasymlambda}\isabound{{\isasymrho}}\ \isabound{t}\ \isabound{r}{\isachardot}{\kern0pt}\ \isavar{gzv}\ \isabound{{\isasymrho}}\ \isabound{t}\ \isabound{r}\ {\isasymand}\ {\isacharparenleft}{\kern0pt}{\isasymforall}\isabound{{\isasymsigma}}\ \isabound{{\isasymrho}{\isadigit{0}}}{\isachardot}{\kern0pt}\ \isaconst{gz{\isacharunderscore}{\kern0pt}fp{\isachardot}{\kern0pt}okR}\ \isabound{{\isasymsigma}}\ \isabound{{\isasymrho}{\isadigit{0}}}\ \isabound{{\isasymrho}}\ {\isasymlongrightarrow}\ \isavar{gzv}\ \isabound{{\isasymrho}{\isadigit{0}}}\ {\isacharparenleft}{\kern0pt}\isabound{{\isasymsigma}}\ {\isasymdownharpoonleft}\ \isabound{t}{\isacharparenright}{\kern0pt}\ \isabound{r}{\isacharparenright}{\kern0pt}{\isacharparenright}{\kern0pt}\ {\isasymand}\ \isavar{ClsE}\ {\isacharparenleft}{\kern0pt}{\isasymlambda}\isabound{{\isasymrho}}\ \isabound{t}\ \isabound{w}{\isachardot}{\kern0pt}\ \isavar{gzh}\ \isabound{{\isasymrho}}\ \isabound{t}\ \isabound{w}\ {\isasymand}\ \isaconst{gz{\isacharunderscore}{\kern0pt}fp{\isachardot}{\kern0pt}slHn}\ \isavar{gzh}\ \isavar{gzv}\ \isabound{{\isasymrho}}\ \isabound{t}\ \isabound{w}{\isacharparenright}{\kern0pt}\ {\isacharparenleft}{\kern0pt}{\isasymlambda}\isabound{{\isasymrho}}\ \isabound{t}\ \isabound{r}{\isachardot}{\kern0pt}\ \isavar{gzv}\ \isabound{{\isasymrho}}\ \isabound{t}\ \isabound{r}\ {\isasymand}\ \isaconst{gz{\isacharunderscore}{\kern0pt}fp{\isachardot}{\kern0pt}slVn}\ \isavar{gzv}\ \isabound{{\isasymrho}}\ \isabound{t}\ \isabound{r}{\isacharparenright}{\kern0pt}}%
}%
\SNIP{Hybrids-Paper-Statements:thm:gzcm-cls-def-0}{%
\isakeywordONE{thm}\isamarkupfalse%
\ gzcm{\isacharunderscore}{\kern0pt}cls{\isacharunderscore}{\kern0pt}def%
\isanewline%
}%
\SNIP{Hybrids-Paper-Statements:thm:gzcm-cls-def-1}{%
\isa{\isaconst{gzcm{\isacharunderscore}{\kern0pt}cls}\ \isavar{mem}\ \isavar{gzv}\ \isavar{ClsS}\ \isavar{ClsR}\ {\isasymequiv}\ {\isacharparenleft}{\kern0pt}{\isacharparenleft}{\kern0pt}{\isacharparenleft}{\kern0pt}{\isasymforall}\isabound{A}{\isachardot}{\kern0pt}\ \isavar{ClsS}\ {\isacharparenleft}{\kern0pt}{\isasymlambda}\isabound{x}{\isachardot}{\kern0pt}\ \isavar{mem}\ \isabound{x}\ \isabound{A}{\isacharparenright}{\kern0pt}{\isacharparenright}{\kern0pt}\ {\isasymand}\ {\isacharparenleft}{\kern0pt}{\isasymforall}\isabound{{\isasymrho}}\ \isabound{t}\ \isabound{r}{\isachardot}{\kern0pt}\ \isavar{ClsS}\ {\isacharparenleft}{\kern0pt}{\isasymlambda}\isabound{x}{\isachardot}{\kern0pt}\ \isavar{gzv}\ {\isacharparenleft}{\kern0pt}\isaconst{case{\isacharunderscore}{\kern0pt}nat}\ {\isacharparenleft}{\kern0pt}\isaconst{VS}\ \isabound{x}{\isacharparenright}{\kern0pt}\ \isabound{{\isasymrho}}{\isacharparenright}{\kern0pt}\ \isabound{t}\ \isabound{r}{\isacharparenright}{\kern0pt}{\isacharparenright}{\kern0pt}{\isacharparenright}{\kern0pt}\ {\isasymand}\ {\isacharparenleft}{\kern0pt}{\isasymforall}\isabound{{\isasymrho}}\ \isabound{k}\ \isabound{t}\ \isabound{r}{\isachardot}{\kern0pt}\ \isavar{ClsS}\ {\isacharparenleft}{\kern0pt}{\isasymlambda}\isabound{x}{\isachardot}{\kern0pt}\ \isavar{gzv}\ {\isacharparenleft}{\kern0pt}\isabound{{\isasymrho}}{\isacharparenleft}{\kern0pt}\isabound{k}\ {\isacharcolon}{\kern0pt}{\isacharequal}{\kern0pt}\ \isaconst{VS}\ \isabound{x}{\isacharparenright}{\kern0pt}{\isacharparenright}{\kern0pt}\ \isabound{t}\ \isabound{r}{\isacharparenright}{\kern0pt}{\isacharparenright}{\kern0pt}\ {\isasymand}\ {\isacharparenleft}{\kern0pt}{\isasymforall}\isabound{P}\ \isabound{Q}{\isachardot}{\kern0pt}\ \isavar{ClsS}\ \isabound{P}\ {\isasymlongrightarrow}\ \isavar{ClsS}\ \isabound{Q}\ {\isasymlongrightarrow}\ \isavar{ClsS}\ {\isacharparenleft}{\kern0pt}{\isasymlambda}\isabound{x}{\isachardot}{\kern0pt}\ \isabound{P}\ \isabound{x}\ {\isasymand}\ \isabound{Q}\ \isabound{x}{\isacharparenright}{\kern0pt}{\isacharparenright}{\kern0pt}{\isacharparenright}{\kern0pt}\ {\isasymand}\ {\isacharparenleft}{\kern0pt}{\isacharparenleft}{\kern0pt}{\isasymforall}\isabound{A}{\isachardot}{\kern0pt}\ \isavar{ClsR}\ {\isacharparenleft}{\kern0pt}{\isasymlambda}\isabound{x}\ \isabound{z}{\isachardot}{\kern0pt}\ \isavar{mem}\ \isabound{x}\ \isabound{A}{\isacharparenright}{\kern0pt}{\isacharparenright}{\kern0pt}\ {\isasymand}\ \isavar{ClsR}\ {\isacharparenleft}{\kern0pt}{\isasymlambda}\isabound{x}\ \isabound{z}{\isachardot}{\kern0pt}\ \isabound{z}\ {\isacharequal}{\kern0pt}\ \isabound{x}{\isacharparenright}{\kern0pt}{\isacharparenright}{\kern0pt}\ {\isasymand}\ {\isacharparenleft}{\kern0pt}{\isasymforall}\isabound{{\isasymrho}}\ \isabound{t}{\isachardot}{\kern0pt}\ \isavar{ClsR}\ {\isacharparenleft}{\kern0pt}{\isasymlambda}\isabound{x}\ \isabound{z}{\isachardot}{\kern0pt}\ \isavar{gzv}\ {\isacharparenleft}{\kern0pt}\isaconst{case{\isacharunderscore}{\kern0pt}nat}\ {\isacharparenleft}{\kern0pt}\isaconst{VS}\ \isabound{x}{\isacharparenright}{\kern0pt}\ \isabound{{\isasymrho}}{\isacharparenright}{\kern0pt}\ \isabound{t}\ {\isacharparenleft}{\kern0pt}\isaconst{VS}\ \isabound{z}{\isacharparenright}{\kern0pt}{\isacharparenright}{\kern0pt}{\isacharparenright}{\kern0pt}\ {\isasymand}\ {\isacharparenleft}{\kern0pt}{\isasymforall}\isabound{R{\isadigit{1}}}\ \isabound{R{\isadigit{2}}}{\isachardot}{\kern0pt}\ \isavar{ClsR}\ \isabound{R{\isadigit{1}}}\ {\isasymlongrightarrow}\ \isavar{ClsR}\ \isabound{R{\isadigit{2}}}\ {\isasymlongrightarrow}\ \isavar{ClsR}\ {\isacharparenleft}{\kern0pt}{\isasymlambda}\isabound{x}\ \isabound{z}{\isachardot}{\kern0pt}\ \isabound{R{\isadigit{1}}}\ \isabound{x}\ \isabound{z}\ {\isasymand}\ \isabound{R{\isadigit{2}}}\ \isabound{x}\ \isabound{z}{\isacharparenright}{\kern0pt}{\isacharparenright}{\kern0pt}\ {\isasymand}\ {\isacharparenleft}{\kern0pt}{\isasymforall}\isabound{R{\isadigit{1}}}{\isachardot}{\kern0pt}\ \isavar{ClsR}\ \isabound{R{\isadigit{1}}}\ {\isasymlongrightarrow}\ \isavar{ClsR}\ {\isacharparenleft}{\kern0pt}{\isasymlambda}\isabound{x}\ \isabound{z}{\isachardot}{\kern0pt}\ {\isasymnot}\ \isabound{R{\isadigit{1}}}\ \isabound{x}\ \isabound{z}{\isacharparenright}{\kern0pt}{\isacharparenright}{\kern0pt}}%
}%
\SNIP{Hybrids-Paper-Statements:thm:gzcm-set-def-0}{%
\isakeywordONE{thm}\isamarkupfalse%
\ gzcm{\isacharunderscore}{\kern0pt}set{\isacharunderscore}{\kern0pt}def%
\isanewline%
}%
\SNIP{Hybrids-Paper-Statements:thm:gzcm-set-def-1}{%
\isa{\isaconst{gzcm{\isacharunderscore}{\kern0pt}set}\ \isavar{mem}\ \isavar{mrep}\ \isavar{msep}\ \isavar{mch}\ \isavar{ClsS}\ \isavar{ClsR}\ {\isasymequiv}\ {\isacharparenleft}{\kern0pt}{\isacharparenleft}{\kern0pt}{\isasymforall}\isabound{P}\ \isabound{z}\ \isabound{A}{\isachardot}{\kern0pt}\ \isavar{ClsS}\ \isabound{P}\ {\isasymlongrightarrow}\ \isavar{mem}\ \isabound{z}\ {\isacharparenleft}{\kern0pt}\isavar{msep}\ \isabound{A}\ \isabound{P}{\isacharparenright}{\kern0pt}\ {\isacharequal}{\kern0pt}\ {\isacharparenleft}{\kern0pt}\isavar{mem}\ \isabound{z}\ \isabound{A}\ {\isasymand}\ \isabound{P}\ \isabound{z}{\isacharparenright}{\kern0pt}{\isacharparenright}{\kern0pt}\ {\isasymand}\ {\isacharparenleft}{\kern0pt}{\isasymforall}\isabound{F}\ \isabound{z}\ \isabound{A}{\isachardot}{\kern0pt}\ \isavar{ClsR}\ {\isacharparenleft}{\kern0pt}{\isasymlambda}\isabound{x}\ \isabound{z}{\isachardot}{\kern0pt}\ \isabound{z}\ {\isacharequal}{\kern0pt}\ \isabound{F}\ \isabound{x}{\isacharparenright}{\kern0pt}\ {\isasymlongrightarrow}\ \isavar{mem}\ \isabound{z}\ {\isacharparenleft}{\kern0pt}\isavar{mrep}\ \isabound{A}\ \isabound{F}{\isacharparenright}{\kern0pt}\ {\isacharequal}{\kern0pt}\ {\isacharparenleft}{\kern0pt}{\isasymexists}\isabound{u}{\isachardot}{\kern0pt}\ \isavar{mem}\ \isabound{u}\ \isabound{A}\ {\isasymand}\ \isabound{z}\ {\isacharequal}{\kern0pt}\ \isabound{F}\ \isabound{u}{\isacharparenright}{\kern0pt}{\isacharparenright}{\kern0pt}{\isacharparenright}{\kern0pt}\ {\isasymand}\ {\isacharparenleft}{\kern0pt}{\isasymforall}\isabound{P}\ \isabound{x}{\isachardot}{\kern0pt}\ \isavar{ClsS}\ \isabound{P}\ {\isasymlongrightarrow}\ \isabound{P}\ \isabound{x}\ {\isasymlongrightarrow}\ \isabound{P}\ {\isacharparenleft}{\kern0pt}\isavar{mch}\ \isabound{P}{\isacharparenright}{\kern0pt}{\isacharparenright}{\kern0pt}\ {\isasymand}\ {\isacharparenleft}{\kern0pt}{\isasymforall}\isabound{P}\ \isabound{x}{\isachardot}{\kern0pt}\ \isavar{ClsS}\ \isabound{P}\ {\isasymlongrightarrow}\ {\isacharparenleft}{\kern0pt}{\isasymforall}\isabound{x}{\isachardot}{\kern0pt}\ {\isacharparenleft}{\kern0pt}{\isasymforall}\isabound{y}{\isachardot}{\kern0pt}\ \isavar{mem}\ \isabound{y}\ \isabound{x}\ {\isasymlongrightarrow}\ \isabound{P}\ \isabound{y}{\isacharparenright}{\kern0pt}\ {\isasymlongrightarrow}\ \isabound{P}\ \isabound{x}{\isacharparenright}{\kern0pt}\ {\isasymlongrightarrow}\ \isabound{P}\ \isabound{x}{\isacharparenright}{\kern0pt}}%
}%
\SNIP{Hybrids-Paper-Statements:thm:gzcm-model2-core-def-0}{%
\isakeywordONE{thm}\isamarkupfalse%
\ gzcm{\isacharunderscore}{\kern0pt}model{\isadigit{2}}{\isacharunderscore}{\kern0pt}core{\isacharunderscore}{\kern0pt}def%
\isanewline%
}%
\SNIP{Hybrids-Paper-Statements:thm:gzcm-model2-core-def-1}{%
\isa{\isaconst{gzcm{\isacharunderscore}{\kern0pt}model{\isadigit{2}}{\isacharunderscore}{\kern0pt}core}\ \isavar{mem}\ \isavar{memp}\ \isavar{mpair}\ \isavar{muni}\ \isavar{mpow}\ \isavar{mrep}\ \isavar{msep}\ \isavar{momg}\ \isavar{mch}\ \isavar{gzh}\ \isavar{gzv}\ \isavar{ClsS}\ \isavar{ClsR}\ {\isasymequiv}\ {\isacharparenleft}{\kern0pt}{\isacharparenleft}{\kern0pt}\isaconst{gzf{\isacharunderscore}{\kern0pt}evalA}\ \isavar{mem}\ \isavar{memp}\ \isavar{mpair}\ \isavar{muni}\ \isavar{mpow}\ \isavar{mrep}\ \isavar{msep}\ \isavar{momg}\ \isavar{mch}\ \isavar{gzh}\ \isavar{gzv}\ {\isasymand}\ \isaconst{gzcm{\isacharunderscore}{\kern0pt}cls}\ \isavar{mem}\ \isavar{gzv}\ \isavar{ClsS}\ \isavar{ClsR}{\isacharparenright}{\kern0pt}\ {\isasymand}\ \isaconst{gzcm{\isacharunderscore}{\kern0pt}set}\ \isavar{mem}\ \isavar{mrep}\ \isavar{msep}\ \isavar{mch}\ \isavar{ClsS}\ \isavar{ClsR}\ {\isasymand}\ \isaconst{zm{\isacharunderscore}{\kern0pt}ext}\ \isavar{mem}{\isacharparenright}{\kern0pt}\ {\isasymand}\ {\isacharparenleft}{\kern0pt}\isaconst{zm{\isacharunderscore}{\kern0pt}empty}\ \isavar{mem}\ \isavar{memp}\ {\isasymand}\ \isaconst{zm{\isacharunderscore}{\kern0pt}pair}\ \isavar{mem}\ \isavar{mpair}{\isacharparenright}{\kern0pt}\ {\isasymand}\ \isaconst{zm{\isacharunderscore}{\kern0pt}union}\ \isavar{mem}\ \isavar{muni}\ {\isasymand}\ \isaconst{zm{\isacharunderscore}{\kern0pt}pow}\ \isavar{mem}\ \isavar{mpow}}%
}%
\SNIP{Hybrids-Paper-Statements:thm:crows-def-0}{%
\isakeywordONE{thm}\isamarkupfalse%
\ crows{\isacharunderscore}{\kern0pt}def%
\isanewline%
}%
\SNIP{Hybrids-Paper-Statements:thm:crows-def-1}{%
\isa{\isaconst{crows}\ \isavar{Rd}\ \isavar{Rr}\ {\isasymequiv}\ \isaconst{length}\ \isavar{Rd}\ {\isacharequal}{\kern0pt}\ \isaconst{length}\ \isavar{Rr}\ {\isasymand}\ {\isacharparenleft}{\kern0pt}{\isasymforall}\isabound{j}\ \isabound{P}\ \isabound{{\isasymGamma}}\ \isabound{c}{\isachardot}{\kern0pt}\ \isabound{j}\ {\isacharless}{\kern0pt}\ \isaconst{length}\ \isavar{Rd}\ {\isasymlongrightarrow}\ {\isacharparenleft}{\kern0pt}\isavar{Rr}\ {\isacharbang}{\kern0pt}\ \isabound{j}{\isacharparenright}{\kern0pt}\ \isabound{P}\ \isabound{{\isasymGamma}}\ \isabound{c}\ {\isasymlongrightarrow}\ \isaconst{pr{\isadigit{2}}fi}\ {\isacharparenleft}{\kern0pt}\isavar{Rd}\ {\isacharbang}{\kern0pt}\ \isabound{j}{\isacharparenright}{\kern0pt}\ {\isasymlangle}{\isasymlbrace}\isabound{P}{\isasymrbrace}{\isacharcomma}{\kern0pt}{\isasymlbrace}\isabound{{\isasymGamma}}{\isasymrbrace}{\isasymrangle}\ {\isasymlbrace}\isabound{c}{\isasymrbrace}\ {\isasymnoteq}\ {\isadigit{0}}{\isacharparenright}{\kern0pt}}%
}%
\SNIP{Hybrids-Paper-Statements:thm:crows-exact-def-0}{%
\isakeywordONE{thm}\isamarkupfalse%
\ crows{\isacharunderscore}{\kern0pt}exact{\isacharunderscore}{\kern0pt}def%
\isanewline%
}%
\SNIP{Hybrids-Paper-Statements:thm:crows-exact-def-1}{%
\isa{\isaconst{crows{\isacharunderscore}{\kern0pt}exact}\ \isavar{Rd}\ \isavar{Rr}\ \isavar{Inv}\ {\isasymequiv}\ \isaconst{length}\ \isavar{Rd}\ {\isacharequal}{\kern0pt}\ \isaconst{length}\ \isavar{Rr}\ {\isasymand}\ {\isacharparenleft}{\kern0pt}{\isasymforall}\isabound{j}\ \isabound{P}\ \isabound{{\isasymGamma}}\ \isabound{c}{\isachardot}{\kern0pt}\ \isabound{j}\ {\isacharless}{\kern0pt}\ \isaconst{length}\ \isavar{Rd}\ {\isasymlongrightarrow}\ \isaconst{pr{\isadigit{2}}fi}\ {\isacharparenleft}{\kern0pt}\isavar{Rd}\ {\isacharbang}{\kern0pt}\ \isabound{j}{\isacharparenright}{\kern0pt}\ {\isasymlangle}{\isasymlbrace}\isabound{P}{\isasymrbrace}{\isacharcomma}{\kern0pt}{\isasymlbrace}\isabound{{\isasymGamma}}{\isasymrbrace}{\isasymrangle}\ {\isasymlbrace}\isabound{c}{\isasymrbrace}\ {\isasymnoteq}\ {\isadigit{0}}\ {\isasymlongrightarrow}\ \isavar{Inv}\ \isabound{{\isasymGamma}}\ \isabound{c}{\isacharparenright}{\kern0pt}\ {\isasymand}\ {\isacharparenleft}{\kern0pt}{\isasymforall}\isabound{j}\ \isabound{P}\ \isabound{{\isasymGamma}}\ \isabound{c}{\isachardot}{\kern0pt}\ \isabound{j}\ {\isacharless}{\kern0pt}\ \isaconst{length}\ \isavar{Rd}\ {\isasymlongrightarrow}\ {\isacharparenleft}{\kern0pt}{\isasymforall}\isabound{{\isasymDelta}}\ \isabound{d}{\isachardot}{\kern0pt}\ \isabound{P}\ {\isasymC}{\isasymlbrakk}\isabound{{\isasymDelta}}\ {\isasymturnstile}\ \isabound{d}{\isasymrbrakk}\ {\isasymlongrightarrow}\ \isavar{Inv}\ \isabound{{\isasymDelta}}\ \isabound{d}{\isacharparenright}{\kern0pt}\ {\isasymlongrightarrow}\ \isaconst{pr{\isadigit{2}}fi}\ {\isacharparenleft}{\kern0pt}\isavar{Rd}\ {\isacharbang}{\kern0pt}\ \isabound{j}{\isacharparenright}{\kern0pt}\ {\isasymlangle}{\isasymlbrace}\isabound{P}{\isasymrbrace}{\isacharcomma}{\kern0pt}{\isasymlbrace}\isabound{{\isasymGamma}}{\isasymrbrace}{\isasymrangle}\ {\isasymlbrace}\isabound{c}{\isasymrbrace}\ {\isasymnoteq}\ {\isadigit{0}}\ {\isasymlongrightarrow}\ {\isacharparenleft}{\kern0pt}\isavar{Rr}\ {\isacharbang}{\kern0pt}\ \isabound{j}{\isacharparenright}{\kern0pt}\ \isabound{P}\ \isabound{{\isasymGamma}}\ \isabound{c}{\isacharparenright}{\kern0pt}}%
}%
\SNIP{Hybrids-Paper-Statements:thm:kur-fo-rec-def-0}{%
\isakeywordONE{thm}\isamarkupfalse%
\ kur{\isacharunderscore}{\kern0pt}fo{\isacharunderscore}{\kern0pt}rec{\isacharunderscore}{\kern0pt}def%
\isanewline%
}%
\SNIP{Hybrids-Paper-Statements:thm:kur-fo-rec-def-1}{%
\isa{\isaconst{kur{\isacharunderscore}{\kern0pt}fo{\isacharunderscore}{\kern0pt}rec}\ \isavar{sS}\ \isavar{sEq}\ \isavar{sMem}\ \isavar{sAll}\ \isavar{W}\ \isavar{HS}\ \isavar{ent}\ \isavar{sPair}\ \isavar{sUni}\ \isavar{sSep}\ \isavar{sEmp}\ \isavar{sRep}\ {\isasymequiv}\ \isaconst{kur{\isacharunderscore}{\kern0pt}fo{\isacharunderscore}{\kern0pt}recs}\ \isavar{sS}\ \isavar{sEq}\ \isavar{sMem}\ \isavar{sAll}\ \isavar{W}\ \isavar{HS}\ \isavar{ent}\ \isavar{sPair}\ \isavar{sUni}\ \isavar{sSep}\ \isavar{sEmp}\ \isavar{sRep}\ {\isasymand}\ \isaconst{gcalc{\isacharunderscore}{\kern0pt}sig{\isacharunderscore}{\kern0pt}nind}\ \isavar{W}\ \isavar{HS}\ \isavar{ent}}%
}%
\SNIP{Hybrids-Paper-Statements:thm:fo-struct-ren-def-0}{%
\isakeywordONE{thm}\isamarkupfalse%
\ fo{\isacharunderscore}{\kern0pt}struct{\isacharunderscore}{\kern0pt}ren{\isacharunderscore}{\kern0pt}def%
\isanewline%
}%
\SNIP{Hybrids-Paper-Statements:thm:fo-struct-ren-def-1}{%
\isa{\isaconst{fo{\isacharunderscore}{\kern0pt}struct{\isacharunderscore}{\kern0pt}ren}\ \isavar{W}\ \isavar{HS}\ \isavar{ent}\ \isavar{Dm}\ \isavar{Eq}\ \isavar{Qf}\ \isavar{Ep}\ \isavar{ehC}\ \isavar{etC}\ \isavar{E{\isadigit{0}}{\isachardot}{\kern0pt}{\isadigit{0}}}\ \isavar{Cn}\ \isavar{At}\ {\isasymequiv}\ \isaconst{fo{\isacharunderscore}{\kern0pt}struct{\isacharunderscore}{\kern0pt}nind}\ \isavar{W}\ \isavar{HS}\ \isavar{ent}\ \isavar{Dm}\ \isavar{Eq}\ \isavar{Qf}\ \isavar{Ep}\ \isavar{ehC}\ \isavar{etC}\ \isavar{E{\isadigit{0}}{\isachardot}{\kern0pt}{\isadigit{0}}}\ \isavar{Cn}\ \isavar{At}\ {\isasymand}\ \isaconst{fo{\isacharunderscore}{\kern0pt}env{\isacharunderscore}{\kern0pt}rec}\ \isavar{W}\ \isavar{HS}\ \isavar{ent}\ \isavar{Dm}\ \isavar{Eq}\ \isavar{Qf}\ \isavar{Ep}\ \isavar{ehC}\ \isavar{etC}\ \isavar{E{\isadigit{0}}{\isachardot}{\kern0pt}{\isadigit{0}}}\ \isavar{Cn}\ {\isasymand}\ \isaconst{fo{\isacharunderscore}{\kern0pt}struct{\isacharunderscore}{\kern0pt}ren{\isacharunderscore}{\kern0pt}axioms}\ \isavar{W}\ \isavar{ent}\ \isavar{Dm}\ \isavar{Ep}\ \isavar{ehC}\ \isavar{etC}\ \isavar{E{\isadigit{0}}{\isachardot}{\kern0pt}{\isadigit{0}}}\ \isavar{Cn}\ \isavar{At}}%
}%
\SNIP{Hybrids-Paper-Statements:thm:fo-struct-ren-axioms-def-0}{%
\isakeywordONE{thm}\isamarkupfalse%
\ fo{\isacharunderscore}{\kern0pt}struct{\isacharunderscore}{\kern0pt}ren{\isacharunderscore}{\kern0pt}axioms{\isacharunderscore}{\kern0pt}def%
\isanewline%
}%
\SNIP{Hybrids-Paper-Statements:thm:fo-struct-ren-axioms-def-1}{%
\isa{\isaconst{fo{\isacharunderscore}{\kern0pt}struct{\isacharunderscore}{\kern0pt}ren{\isacharunderscore}{\kern0pt}axioms}\ \isavar{W}\ \isavar{ent}\ \isavar{Dm}\ \isavar{Ep}\ \isavar{ehC}\ \isavar{etC}\ \isavar{E{\isadigit{0}}{\isachardot}{\kern0pt}{\isadigit{0}}}\ \isavar{Cn}\ \isavar{At}\ {\isasymequiv}\ {\isasymforall}\isabound{{\isasymGamma}}\ \isabound{w}\ \isabound{y}\ \isabound{e}{\isachardot}{\kern0pt}\ \isaconst{wfcW}\ \isavar{W}\ \isabound{{\isasymGamma}}\ {\isasymlongrightarrow}\ \isavar{ent}\ \isabound{{\isasymGamma}}\ {\isacharparenleft}{\kern0pt}\isaconst{rga{\isachardot}{\kern0pt}trmNat}\ \isabound{w}{\isacharparenright}{\kern0pt}\ {\isasymlongrightarrow}\ \isaconst{rga{\isachardot}{\kern0pt}wft}\ \isabound{w}\ {\isasymlongrightarrow}\ \isavar{ent}\ \isabound{{\isasymGamma}}\ {\isacharparenleft}{\kern0pt}\isaconst{rga{\isachardot}{\kern0pt}trmNat}\ \isabound{y}{\isacharparenright}{\kern0pt}\ {\isasymlongrightarrow}\ \isaconst{rga{\isachardot}{\kern0pt}wft}\ \isabound{y}\ {\isasymlongrightarrow}\ \isavar{ent}\ \isabound{{\isasymGamma}}\ {\isacharparenleft}{\kern0pt}\isaconst{rga{\isachardot}{\kern0pt}zsx{\isacharunderscore}{\kern0pt}gAt}\ {\isacharparenleft}{\kern0pt}\isaconst{rga{\isachardot}{\kern0pt}cpSnd}\ \isabound{y}{\isacharparenright}{\kern0pt}{\isacharparenright}{\kern0pt}\ {\isasymlongrightarrow}\ \isavar{ent}\ \isabound{{\isasymGamma}}\ {\isacharparenleft}{\kern0pt}\isavar{Dm}\ \isabound{e}{\isacharparenright}{\kern0pt}\ {\isasymlongrightarrow}\ \isaconst{gcalc{\isacharunderscore}{\kern0pt}sig{\isachardot}{\kern0pt}zsx{\isacharunderscore}{\kern0pt}bic}\ \isavar{ent}\ \isabound{{\isasymGamma}}\ {\isacharparenleft}{\kern0pt}\isavar{At}\ {\isacharparenleft}{\kern0pt}\isaconst{rga{\isachardot}{\kern0pt}zrn{\isacharunderscore}{\kern0pt}iRenG}\ \isabound{w}\ \isabound{y}{\isacharparenright}{\kern0pt}\ \isabound{e}{\isacharparenright}{\kern0pt}\ {\isacharparenleft}{\kern0pt}\isavar{At}\ {\isacharparenleft}{\kern0pt}\isaconst{rga{\isachardot}{\kern0pt}cpSnd}\ \isabound{y}{\isacharparenright}{\kern0pt}\ {\isacharparenleft}{\kern0pt}\isaconst{fo{\isacharunderscore}{\kern0pt}env{\isachardot}{\kern0pt}zrn{\isacharunderscore}{\kern0pt}renv}\ \isavar{Ep}\ \isavar{ehC}\ \isavar{etC}\ \isavar{E{\isadigit{0}}{\isachardot}{\kern0pt}{\isadigit{0}}}\ \isavar{Cn}\ {\isacharparenleft}{\kern0pt}\isaconst{rga{\isachardot}{\kern0pt}zrn{\isacharunderscore}{\kern0pt}liftN}\ \isabound{w}\ {\isacharparenleft}{\kern0pt}\isaconst{rga{\isachardot}{\kern0pt}cpFst}\ \isabound{y}{\isacharparenright}{\kern0pt}{\isacharparenright}{\kern0pt}\ \isabound{e}{\isacharparenright}{\kern0pt}{\isacharparenright}{\kern0pt}}%
}%
\SNIP{Hybrids-Paper-Statements:thm:kur-fo-nind-def-0}{%
\isakeywordONE{thm}\isamarkupfalse%
\ kur{\isacharunderscore}{\kern0pt}fo{\isacharunderscore}{\kern0pt}nind{\isacharunderscore}{\kern0pt}def%
\isanewline%
}%
\SNIP{Hybrids-Paper-Statements:thm:kur-fo-nind-def-1}{%
\isa{\isaconst{kur{\isacharunderscore}{\kern0pt}fo{\isacharunderscore}{\kern0pt}nind}\ \isavar{sS}\ \isavar{sEq}\ \isavar{sMem}\ \isavar{sAll}\ \isavar{W}\ \isavar{HS}\ \isavar{ent}\ \isavar{sPair}\ \isavar{sUni}\ \isavar{sSep}\ \isavar{sEmp}\ \isavar{sRep}\ {\isasymequiv}\ \isaconst{kur{\isacharunderscore}{\kern0pt}fo{\isacharunderscore}{\kern0pt}rec}\ \isavar{sS}\ \isavar{sEq}\ \isavar{sMem}\ \isavar{sAll}\ \isavar{W}\ \isavar{HS}\ \isavar{ent}\ \isavar{sPair}\ \isavar{sUni}\ \isavar{sSep}\ \isavar{sEmp}\ \isavar{sRep}\ {\isasymand}\ \isaconst{gsetW{\isacharunderscore}{\kern0pt}sati}\ \isavar{sS}\ \isavar{sEq}\ \isavar{sMem}\ \isavar{sAll}\ \isavar{W}\ \isavar{HS}\ \isavar{ent}}%
}%
\SNIP{Hybrids-Paper-Statements:thm:cz-zfa-inf-def-0}{%
\isakeywordONE{thm}\isamarkupfalse%
\ cz{\isacharunderscore}{\kern0pt}zfa{\isacharunderscore}{\kern0pt}inf{\isacharunderscore}{\kern0pt}def%
\isanewline%
}%
\SNIP{Hybrids-Paper-Statements:thm:cz-zfa-inf-def-1}{%
\isa{\isaconst{cz{\isacharunderscore}{\kern0pt}zfa{\isacharunderscore}{\kern0pt}inf}\ \isavar{sS}\ \isavar{sEq}\ \isavar{sMem}\ \isavar{sAll}\ \isavar{W}\ \isavar{HS}\ \isavar{ent}\ \isavar{sPair}\ \isavar{sUni}\ \isavar{sSep}\ \isavar{sEmp}\ \isavar{sRep}\ \isavar{sPow}\ \isavar{sCh}\ \isavar{sOmg}\ {\isasymequiv}\ \isaconst{cz{\isacharunderscore}{\kern0pt}zfa}\ \isavar{sS}\ \isavar{sEq}\ \isavar{sMem}\ \isavar{sAll}\ \isavar{W}\ \isavar{HS}\ \isavar{ent}\ \isavar{sPair}\ \isavar{sUni}\ \isavar{sSep}\ \isavar{sEmp}\ \isavar{sRep}\ \isavar{sPow}\ \isavar{sCh}\ {\isasymand}\ \isaconst{gsetW{\isacharunderscore}{\kern0pt}inf}\ \isavar{sS}\ \isavar{sEq}\ \isavar{sMem}\ \isavar{sAll}\ \isavar{W}\ \isavar{HS}\ \isavar{ent}\ \isavar{sEmp}\ \isavar{sPair}\ \isavar{sUni}\ \isavar{sOmg}}%
}%
\SNIP{Hybrids-Paper-Statements:thm:gms-psig-def-0}{%
\isakeywordONE{thm}\isamarkupfalse%
\ gms{\isacharunderscore}{\kern0pt}psig{\isacharunderscore}{\kern0pt}def%
\isanewline%
}%
\SNIP{Hybrids-Paper-Statements:thm:gms-psig-def-1}{%
\isa{\isaconst{gms{\isacharunderscore}{\kern0pt}psig}\ \isavar{sC}\ \isavar{sT}\ \isavar{sTE}\ \isavar{sE}\ \isavar{sEE}\ \isavar{sExt}\ \isavar{sEmp}\ \isavar{stT}\ \isavar{stO}\ \isavar{sVr}\ \isavar{jsT}\ \isavar{jsO}\ \isavar{jV}\ \isavar{jlT}\ \isavar{jlO}\ \isavar{jiT}\ \isavar{jiO}\ \isavar{ji{\isadigit{2}}O}\ \isavar{eT}\ \isavar{eO}\ {\isasymequiv}\ \isaconst{gms{\isacharunderscore}{\kern0pt}tgt}\ \isavar{sC}\ \isavar{sT}\ \isavar{sTE}\ \isavar{sE}\ \isavar{sEE}\ \isavar{sExt}\ \isavar{sEmp}\ \isavar{stT}\ \isavar{stO}\ \isavar{sVr}\ {\isasymand}\ \isaconst{gms{\isacharunderscore}{\kern0pt}psig{\isacharunderscore}{\kern0pt}axioms}\ \isavar{stT}\ \isavar{stO}\ \isavar{sVr}\ \isavar{jsT}\ \isavar{jsO}\ \isavar{jV}\ \isavar{jlT}\ \isavar{jlO}\ \isavar{jiT}\ \isavar{jiO}\ \isavar{ji{\isadigit{2}}O}\ \isavar{eT}\ \isavar{eO}}%
}%
\SNIP{Hybrids-Paper-Statements:thm:gms-psig-axioms-def-0}{%
\isakeywordONE{thm}\isamarkupfalse%
\ gms{\isacharunderscore}{\kern0pt}psig{\isacharunderscore}{\kern0pt}axioms{\isacharunderscore}{\kern0pt}def%
\isanewline%
}%
\SNIP{Hybrids-Paper-Statements:thm:gms-psig-axioms-def-1}{%
\isa{\isaconst{gms{\isacharunderscore}{\kern0pt}psig{\isacharunderscore}{\kern0pt}axioms}\ \isavar{stT}\ \isavar{stO}\ \isavar{sVr}\ \isavar{jsT}\ \isavar{jsO}\ \isavar{jV}\ \isavar{jlT}\ \isavar{jlO}\ \isavar{jiT}\ \isavar{jiO}\ \isavar{ji{\isadigit{2}}O}\ \isavar{eT}\ \isavar{eO}\ {\isasymequiv}\ {\isacharparenleft}{\kern0pt}{\isacharparenleft}{\kern0pt}{\isacharparenleft}{\kern0pt}{\isasymforall}\isabound{{\isasymsigma}}\ \isabound{A}{\isachardot}{\kern0pt}\ \isavar{eT}\ {\isacharparenleft}{\kern0pt}\isavar{jsT}\ \isabound{{\isasymsigma}}\ \isabound{A}{\isacharparenright}{\kern0pt}\ {\isacharequal}{\kern0pt}\ \isavar{stT}\ {\isacharparenleft}{\kern0pt}{\isasymlambda}\isabound{i}{\isachardot}{\kern0pt}\ \isavar{eO}\ {\isacharparenleft}{\kern0pt}\isabound{{\isasymsigma}}\ \isabound{i}{\isacharparenright}{\kern0pt}{\isacharparenright}{\kern0pt}\ {\isacharparenleft}{\kern0pt}\isavar{eT}\ \isabound{A}{\isacharparenright}{\kern0pt}{\isacharparenright}{\kern0pt}\ {\isasymand}\ {\isacharparenleft}{\kern0pt}{\isasymforall}\isabound{{\isasymsigma}}\ \isabound{a}{\isachardot}{\kern0pt}\ \isavar{eO}\ {\isacharparenleft}{\kern0pt}\isavar{jsO}\ \isabound{{\isasymsigma}}\ \isabound{a}{\isacharparenright}{\kern0pt}\ {\isacharequal}{\kern0pt}\ \isavar{stO}\ {\isacharparenleft}{\kern0pt}{\isasymlambda}\isabound{i}{\isachardot}{\kern0pt}\ \isavar{eO}\ {\isacharparenleft}{\kern0pt}\isabound{{\isasymsigma}}\ \isabound{i}{\isacharparenright}{\kern0pt}{\isacharparenright}{\kern0pt}\ {\isacharparenleft}{\kern0pt}\isavar{eO}\ \isabound{a}{\isacharparenright}{\kern0pt}{\isacharparenright}{\kern0pt}{\isacharparenright}{\kern0pt}\ {\isasymand}\ {\isacharparenleft}{\kern0pt}{\isasymforall}\isabound{i}{\isachardot}{\kern0pt}\ \isavar{eO}\ {\isacharparenleft}{\kern0pt}\isavar{jV}\ \isabound{i}{\isacharparenright}{\kern0pt}\ {\isacharequal}{\kern0pt}\ \isavar{sVr}\ \isabound{i}{\isacharparenright}{\kern0pt}\ {\isasymand}\ {\isacharparenleft}{\kern0pt}{\isasymforall}\isabound{A}{\isachardot}{\kern0pt}\ \isavar{jlT}\ \isabound{A}\ {\isacharequal}{\kern0pt}\ \isavar{jsT}\ {\isacharparenleft}{\kern0pt}{\isasymlambda}\isabound{i}{\isachardot}{\kern0pt}\ \isavar{jV}\ {\isacharparenleft}{\kern0pt}\isaconst{Suc}\ \isabound{i}{\isacharparenright}{\kern0pt}{\isacharparenright}{\kern0pt}\ \isabound{A}{\isacharparenright}{\kern0pt}{\isacharparenright}{\kern0pt}\ {\isasymand}\ {\isacharparenleft}{\kern0pt}{\isacharparenleft}{\kern0pt}{\isasymforall}\isabound{a}{\isachardot}{\kern0pt}\ \isavar{jlO}\ \isabound{a}\ {\isacharequal}{\kern0pt}\ \isavar{jsO}\ {\isacharparenleft}{\kern0pt}{\isasymlambda}\isabound{i}{\isachardot}{\kern0pt}\ \isavar{jV}\ {\isacharparenleft}{\kern0pt}\isaconst{Suc}\ \isabound{i}{\isacharparenright}{\kern0pt}{\isacharparenright}{\kern0pt}\ \isabound{a}{\isacharparenright}{\kern0pt}\ {\isasymand}\ {\isacharparenleft}{\kern0pt}{\isasymforall}\isabound{a}\ \isabound{B}{\isachardot}{\kern0pt}\ \isavar{jiT}\ \isabound{a}\ \isabound{B}\ {\isacharequal}{\kern0pt}\ \isavar{jsT}\ {\isacharparenleft}{\kern0pt}\isaconst{case{\isacharunderscore}{\kern0pt}nat}\ \isabound{a}\ \isavar{jV}{\isacharparenright}{\kern0pt}\ \isabound{B}{\isacharparenright}{\kern0pt}{\isacharparenright}{\kern0pt}\ {\isasymand}\ {\isacharparenleft}{\kern0pt}{\isasymforall}\isabound{a}\ \isabound{b}{\isachardot}{\kern0pt}\ \isavar{jiO}\ \isabound{a}\ \isabound{b}\ {\isacharequal}{\kern0pt}\ \isavar{jsO}\ {\isacharparenleft}{\kern0pt}\isaconst{case{\isacharunderscore}{\kern0pt}nat}\ \isabound{a}\ \isavar{jV}{\isacharparenright}{\kern0pt}\ \isabound{b}{\isacharparenright}{\kern0pt}\ {\isasymand}\ {\isacharparenleft}{\kern0pt}{\isasymforall}\isabound{a}\ \isabound{b}\ \isabound{d}{\isachardot}{\kern0pt}\ \isavar{ji{\isadigit{2}}O}\ \isabound{a}\ \isabound{b}\ \isabound{d}\ {\isacharequal}{\kern0pt}\ \isavar{jsO}\ {\isacharparenleft}{\kern0pt}\isaconst{case{\isacharunderscore}{\kern0pt}nat}\ \isabound{b}\ {\isacharparenleft}{\kern0pt}\isaconst{case{\isacharunderscore}{\kern0pt}nat}\ \isabound{a}\ \isavar{jV}{\isacharparenright}{\kern0pt}{\isacharparenright}{\kern0pt}\ \isabound{d}{\isacharparenright}{\kern0pt}}%
}%
\SNIP{Hybrids-Paper-Statements:thm:fo-dom-def-0}{%
\isakeywordONE{thm}\isamarkupfalse%
\ fo{\isacharunderscore}{\kern0pt}dom{\isacharunderscore}{\kern0pt}def%
\isanewline%
}%
\SNIP{Hybrids-Paper-Statements:thm:fo-dom-def-1}{%
\isa{\isaconst{fo{\isacharunderscore}{\kern0pt}dom}\ \isavar{W}\ \isavar{HS}\ \isavar{ent}\ \isavar{Dm}\ \isavar{Eq}\ \isavar{Qf}\ {\isasymequiv}\ \isaconst{gcalc{\isacharunderscore}{\kern0pt}sig{\isacharunderscore}{\kern0pt}spine}\ \isavar{W}\ \isavar{HS}\ \isavar{ent}\ {\isasymand}\ \isaconst{fo{\isacharunderscore}{\kern0pt}dom{\isacharunderscore}{\kern0pt}axioms}\ \isavar{W}\ \isavar{HS}\ \isavar{ent}\ \isavar{Dm}\ \isavar{Eq}\ \isavar{Qf}}%
}%
\SNIP{Hybrids-Paper-Statements:thm:fo-dom-axioms-def-0}{%
\isakeywordONE{thm}\isamarkupfalse%
\ fo{\isacharunderscore}{\kern0pt}dom{\isacharunderscore}{\kern0pt}axioms{\isacharunderscore}{\kern0pt}def%
\isanewline%
}%
\SNIP{Hybrids-Paper-Statements:thm:fo-dom-axioms-def-1}{%
\isa{\isaconst{fo{\isacharunderscore}{\kern0pt}dom{\isacharunderscore}{\kern0pt}axioms}\ \isavar{W}\ \isavar{HS}\ \isavar{ent}\ \isavar{Dm}\ \isavar{Eq}\ \isavar{Qf}\ {\isasymequiv}\ {\isacharparenleft}{\kern0pt}{\isacharparenleft}{\kern0pt}{\isacharparenleft}{\kern0pt}{\isacharparenleft}{\kern0pt}{\isasymforall}\isabound{g}\ \isabound{a}{\isachardot}{\kern0pt}\ \isabound{g}\ {\isasymdownharpoonleft}\ \isavar{Dm}\ \isabound{a}\ {\isacharequal}{\kern0pt}\ \isavar{Dm}\ {\isacharparenleft}{\kern0pt}\isabound{g}\ {\isasymdownharpoonleft}\ \isabound{a}{\isacharparenright}{\kern0pt}{\isacharparenright}{\kern0pt}\ {\isasymand}\ {\isacharparenleft}{\kern0pt}{\isasymforall}\isabound{g}\ \isabound{a}\ \isabound{b}{\isachardot}{\kern0pt}\ \isabound{g}\ {\isasymdownharpoonleft}\ \isavar{Eq}\ \isabound{a}\ \isabound{b}\ {\isacharequal}{\kern0pt}\ \isavar{Eq}\ {\isacharparenleft}{\kern0pt}\isabound{g}\ {\isasymdownharpoonleft}\ \isabound{a}{\isacharparenright}{\kern0pt}\ {\isacharparenleft}{\kern0pt}\isabound{g}\ {\isasymdownharpoonleft}\ \isabound{b}{\isacharparenright}{\kern0pt}{\isacharparenright}{\kern0pt}{\isacharparenright}{\kern0pt}\ {\isasymand}\ {\isacharparenleft}{\kern0pt}{\isasymforall}\isabound{g}\ \isabound{f}{\isachardot}{\kern0pt}\ \isabound{g}\ {\isasymdownharpoonleft}\ \isavar{Qf}\ \isabound{f}\ {\isacharequal}{\kern0pt}\ \isavar{Qf}\ {\isacharparenleft}{\kern0pt}\isabound{g}\ {\isasymdownharpoonleft}\ \isabound{f}{\isacharparenright}{\kern0pt}{\isacharparenright}{\kern0pt}\ {\isasymand}\ {\isacharparenleft}{\kern0pt}{\isasymforall}\isabound{a}{\isachardot}{\kern0pt}\ \isavar{W}\ {\isacharparenleft}{\kern0pt}\isavar{Dm}\ \isabound{a}{\isacharparenright}{\kern0pt}\ {\isacharequal}{\kern0pt}\ \isavar{W}\ \isabound{a}{\isacharparenright}{\kern0pt}{\isacharparenright}{\kern0pt}\ {\isasymand}\ {\isacharparenleft}{\kern0pt}{\isacharparenleft}{\kern0pt}{\isasymforall}\isabound{a}\ \isabound{b}{\isachardot}{\kern0pt}\ \isavar{W}\ {\isacharparenleft}{\kern0pt}\isavar{Eq}\ \isabound{a}\ \isabound{b}{\isacharparenright}{\kern0pt}\ {\isacharequal}{\kern0pt}\ {\isacharparenleft}{\kern0pt}\isavar{W}\ \isabound{a}\ {\isasymand}\ \isavar{W}\ \isabound{b}{\isacharparenright}{\kern0pt}{\isacharparenright}{\kern0pt}\ {\isasymand}\ {\isacharparenleft}{\kern0pt}{\isasymforall}\isabound{f}{\isachardot}{\kern0pt}\ \isavar{W}\ {\isacharparenleft}{\kern0pt}\isavar{Qf}\ \isabound{f}{\isacharparenright}{\kern0pt}\ {\isacharequal}{\kern0pt}\ \isavar{W}\ \isabound{f}{\isacharparenright}{\kern0pt}{\isacharparenright}{\kern0pt}\ {\isasymand}\ {\isacharparenleft}{\kern0pt}{\isasymforall}\isabound{{\isasymGamma}}\ \isabound{a}{\isachardot}{\kern0pt}\ \isavar{ent}\ \isabound{{\isasymGamma}}\ {\isacharparenleft}{\kern0pt}\isavar{Dm}\ \isabound{a}{\isacharparenright}{\kern0pt}\ {\isasymlongrightarrow}\ \isavar{ent}\ \isabound{{\isasymGamma}}\ {\isacharparenleft}{\kern0pt}\isavar{Eq}\ \isabound{a}\ \isabound{a}{\isacharparenright}{\kern0pt}{\isacharparenright}{\kern0pt}\ {\isasymand}\ {\isacharparenleft}{\kern0pt}{\isasymforall}\isabound{{\isasymGamma}}\ \isabound{a}\ \isabound{b}{\isachardot}{\kern0pt}\ \isavar{ent}\ \isabound{{\isasymGamma}}\ {\isacharparenleft}{\kern0pt}\isavar{Eq}\ \isabound{a}\ \isabound{b}{\isacharparenright}{\kern0pt}\ {\isasymlongrightarrow}\ \isavar{ent}\ \isabound{{\isasymGamma}}\ {\isacharparenleft}{\kern0pt}\isavar{Dm}\ \isabound{a}{\isacharparenright}{\kern0pt}{\isacharparenright}{\kern0pt}{\isacharparenright}{\kern0pt}\ {\isasymand}\ {\isacharparenleft}{\kern0pt}{\isacharparenleft}{\kern0pt}{\isacharparenleft}{\kern0pt}{\isasymforall}\isabound{{\isasymGamma}}\ \isabound{a}\ \isabound{b}{\isachardot}{\kern0pt}\ \isavar{ent}\ \isabound{{\isasymGamma}}\ {\isacharparenleft}{\kern0pt}\isavar{Eq}\ \isabound{a}\ \isabound{b}{\isacharparenright}{\kern0pt}\ {\isasymlongrightarrow}\ \isavar{ent}\ \isabound{{\isasymGamma}}\ {\isacharparenleft}{\kern0pt}\isavar{Dm}\ \isabound{b}{\isacharparenright}{\kern0pt}{\isacharparenright}{\kern0pt}\ {\isasymand}\ {\isacharparenleft}{\kern0pt}{\isasymforall}\isabound{{\isasymGamma}}\ \isabound{a}\ \isabound{b}{\isachardot}{\kern0pt}\ \isavar{ent}\ \isabound{{\isasymGamma}}\ {\isacharparenleft}{\kern0pt}\isavar{Eq}\ \isabound{a}\ \isabound{b}{\isacharparenright}{\kern0pt}\ {\isasymlongrightarrow}\ \isavar{ent}\ \isabound{{\isasymGamma}}\ {\isacharparenleft}{\kern0pt}\isavar{Eq}\ \isabound{b}\ \isabound{a}{\isacharparenright}{\kern0pt}{\isacharparenright}{\kern0pt}{\isacharparenright}{\kern0pt}\ {\isasymand}\ {\isacharparenleft}{\kern0pt}{\isasymforall}\isabound{{\isasymGamma}}\ \isabound{a}\ \isabound{b}\ \isabound{i}\ \isabound{p}{\isachardot}{\kern0pt}\ \isavar{ent}\ \isabound{{\isasymGamma}}\ {\isacharparenleft}{\kern0pt}\isavar{Eq}\ \isabound{a}\ \isabound{b}{\isacharparenright}{\kern0pt}\ {\isasymlongrightarrow}\ \isavar{ent}\ \isabound{{\isasymGamma}}\ {\isacharparenleft}{\kern0pt}{\isacharbrackleft}{\kern0pt}\isabound{i}{\isasymZpinj}\isabound{a}{\isacharbrackright}{\kern0pt}\isabound{p}{\isacharparenright}{\kern0pt}\ {\isasymlongrightarrow}\ \isavar{W}\ \isabound{p}\ {\isasymlongrightarrow}\ \isavar{ent}\ \isabound{{\isasymGamma}}\ {\isacharparenleft}{\kern0pt}{\isacharbrackleft}{\kern0pt}\isabound{i}{\isasymZpinj}\isabound{b}{\isacharbrackright}{\kern0pt}\isabound{p}{\isacharparenright}{\kern0pt}{\isacharparenright}{\kern0pt}\ {\isasymand}\ {\isacharparenleft}{\kern0pt}{\isasymforall}\isabound{{\isasymGamma}}\ \isabound{a}\ \isabound{b}{\isachardot}{\kern0pt}\ \isavar{ent}\ \isabound{{\isasymGamma}}\ {\isacharparenleft}{\kern0pt}\isavar{Dm}\ \isabound{a}{\isacharparenright}{\kern0pt}\ {\isasymlongrightarrow}\ \isavar{ent}\ \isabound{{\isasymGamma}}\ {\isacharparenleft}{\kern0pt}\isavar{Dm}\ \isabound{b}{\isacharparenright}{\kern0pt}\ {\isasymlongrightarrow}\ \isavar{ent}\ \isabound{{\isasymGamma}}\ {\isacharparenleft}{\kern0pt}\isaconst{rga{\isachardot}{\kern0pt}trmTypeBool}\ {\isacharparenleft}{\kern0pt}\isavar{Eq}\ \isabound{a}\ \isabound{b}{\isacharparenright}{\kern0pt}{\isacharparenright}{\kern0pt}{\isacharparenright}{\kern0pt}{\isacharparenright}{\kern0pt}\ {\isasymand}\ {\isacharparenleft}{\kern0pt}{\isacharparenleft}{\kern0pt}{\isasymforall}\isabound{t}\ \isabound{t{\isacharprime}{\kern0pt}}\ \isabound{{\isasymGamma}}{\isachardot}{\kern0pt}\ \isavar{HS}\ \isabound{t}\ \isabound{t{\isacharprime}{\kern0pt}}\ {\isasymlongrightarrow}\ \isavar{ent}\ \isabound{{\isasymGamma}}\ {\isacharparenleft}{\kern0pt}\isavar{Dm}\ \isabound{t{\isacharprime}{\kern0pt}}{\isacharparenright}{\kern0pt}\ {\isasymlongrightarrow}\ \isavar{ent}\ \isabound{{\isasymGamma}}\ {\isacharparenleft}{\kern0pt}\isavar{Eq}\ \isabound{t}\ \isabound{t{\isacharprime}{\kern0pt}}{\isacharparenright}{\kern0pt}{\isacharparenright}{\kern0pt}\ {\isasymand}\ {\isacharparenleft}{\kern0pt}{\isasymforall}\isabound{{\isasymGamma}}\ \isabound{f}{\isachardot}{\kern0pt}\ \isavar{ent}\ {\isacharparenleft}{\kern0pt}\isavar{Dm}\ \isactrlbold v\isactrlsub {\isadigit{0}}\ {\isasymtriangleright}\ {\isasymupharpoonleft}\isabound{{\isasymGamma}}{\isacharparenright}{\kern0pt}\ {\isacharparenleft}{\kern0pt}\isaconst{rga{\isachardot}{\kern0pt}trmApp}\ {\isacharparenleft}{\kern0pt}{\isasymupharpoonleft}\isabound{f}{\isacharparenright}{\kern0pt}\ \isactrlbold v\isactrlsub {\isadigit{0}}{\isacharparenright}{\kern0pt}\ {\isasymlongrightarrow}\ \isavar{ent}\ \isabound{{\isasymGamma}}\ {\isacharparenleft}{\kern0pt}\isavar{Qf}\ \isabound{f}{\isacharparenright}{\kern0pt}{\isacharparenright}{\kern0pt}{\isacharparenright}{\kern0pt}\ {\isasymand}\ {\isacharparenleft}{\kern0pt}{\isasymforall}\isabound{{\isasymGamma}}\ \isabound{f}\ \isabound{a}{\isachardot}{\kern0pt}\ \isavar{ent}\ \isabound{{\isasymGamma}}\ {\isacharparenleft}{\kern0pt}\isavar{Qf}\ \isabound{f}{\isacharparenright}{\kern0pt}\ {\isasymlongrightarrow}\ \isavar{ent}\ \isabound{{\isasymGamma}}\ {\isacharparenleft}{\kern0pt}\isavar{Dm}\ \isabound{a}{\isacharparenright}{\kern0pt}\ {\isasymlongrightarrow}\ \isavar{ent}\ \isabound{{\isasymGamma}}\ {\isacharparenleft}{\kern0pt}\isaconst{rga{\isachardot}{\kern0pt}trmApp}\ \isabound{f}\ \isabound{a}{\isacharparenright}{\kern0pt}{\isacharparenright}{\kern0pt}\ {\isasymand}\ {\isacharparenleft}{\kern0pt}{\isasymforall}\isabound{{\isasymGamma}}\ \isabound{f}\ \isabound{a}{\isachardot}{\kern0pt}\ \isavar{ent}\ \isabound{{\isasymGamma}}\ {\isacharparenleft}{\kern0pt}\isaconst{rga{\isachardot}{\kern0pt}trmNeg}\ {\isacharparenleft}{\kern0pt}\isaconst{rga{\isachardot}{\kern0pt}trmApp}\ \isabound{f}\ \isabound{a}{\isacharparenright}{\kern0pt}{\isacharparenright}{\kern0pt}\ {\isasymlongrightarrow}\ \isavar{ent}\ \isabound{{\isasymGamma}}\ {\isacharparenleft}{\kern0pt}\isavar{Dm}\ \isabound{a}{\isacharparenright}{\kern0pt}\ {\isasymlongrightarrow}\ \isavar{ent}\ \isabound{{\isasymGamma}}\ {\isacharparenleft}{\kern0pt}\isaconst{rga{\isachardot}{\kern0pt}trmNeg}\ {\isacharparenleft}{\kern0pt}\isavar{Qf}\ \isabound{f}{\isacharparenright}{\kern0pt}{\isacharparenright}{\kern0pt}{\isacharparenright}{\kern0pt}\ {\isasymand}\ {\isacharparenleft}{\kern0pt}{\isasymforall}\isabound{{\isasymGamma}}\ \isabound{f}\ \isabound{c}{\isachardot}{\kern0pt}\ \isavar{ent}\ \isabound{{\isasymGamma}}\ {\isacharparenleft}{\kern0pt}\isaconst{rga{\isachardot}{\kern0pt}trmNeg}\ {\isacharparenleft}{\kern0pt}\isavar{Qf}\ \isabound{f}{\isacharparenright}{\kern0pt}{\isacharparenright}{\kern0pt}\ {\isasymlongrightarrow}\ \isavar{ent}\ {\isacharparenleft}{\kern0pt}\isavar{Dm}\ \isactrlbold v\isactrlsub {\isadigit{0}}\ {\isasymtriangleright}\ \isaconst{rga{\isachardot}{\kern0pt}trmNeg}\ {\isacharparenleft}{\kern0pt}\isaconst{rga{\isachardot}{\kern0pt}trmApp}\ {\isacharparenleft}{\kern0pt}{\isasymupharpoonleft}\isabound{f}{\isacharparenright}{\kern0pt}\ \isactrlbold v\isactrlsub {\isadigit{0}}{\isacharparenright}{\kern0pt}\ {\isasymtriangleright}\ {\isasymupharpoonleft}\isabound{{\isasymGamma}}{\isacharparenright}{\kern0pt}\ {\isacharparenleft}{\kern0pt}{\isasymupharpoonleft}\isabound{c}{\isacharparenright}{\kern0pt}\ {\isasymlongrightarrow}\ \isavar{ent}\ \isabound{{\isasymGamma}}\ \isabound{c}{\isacharparenright}{\kern0pt}}%
}%
\SNIP{Hybrids-Paper-Statements:thm:fo-env-def-0}{%
\isakeywordONE{thm}\isamarkupfalse%
\ fo{\isacharunderscore}{\kern0pt}env{\isacharunderscore}{\kern0pt}def%
\isanewline%
}%
\SNIP{Hybrids-Paper-Statements:thm:fo-env-def-1}{%
\isa{\isaconst{fo{\isacharunderscore}{\kern0pt}env}\ \isavar{W}\ \isavar{HS}\ \isavar{ent}\ \isavar{Dm}\ \isavar{Eq}\ \isavar{Qf}\ \isavar{Ep}\ \isavar{ehC}\ \isavar{etC}\ \isavar{E{\isadigit{0}}{\isachardot}{\kern0pt}{\isadigit{0}}}\ \isavar{Cn}\ {\isasymequiv}\ \isaconst{fo{\isacharunderscore}{\kern0pt}dom}\ \isavar{W}\ \isavar{HS}\ \isavar{ent}\ \isavar{Dm}\ \isavar{Eq}\ \isavar{Qf}\ {\isasymand}\ \isaconst{gcalc{\isacharunderscore}{\kern0pt}sig{\isacharunderscore}{\kern0pt}spineR}\ \isavar{W}\ \isavar{HS}\ \isavar{ent}\ {\isasymand}\ \isaconst{fo{\isacharunderscore}{\kern0pt}env{\isacharunderscore}{\kern0pt}axioms}\ \isavar{W}\ \isavar{ent}\ \isavar{Dm}\ \isavar{Eq}\ \isavar{Ep}\ \isavar{ehC}\ \isavar{etC}\ \isavar{E{\isadigit{0}}{\isachardot}{\kern0pt}{\isadigit{0}}}\ \isavar{Cn}}%
}%
\SNIP{Hybrids-Paper-Statements:thm:fo-env-axioms-def-0}{%
\isakeywordONE{thm}\isamarkupfalse%
\ fo{\isacharunderscore}{\kern0pt}env{\isacharunderscore}{\kern0pt}axioms{\isacharunderscore}{\kern0pt}def%
\isanewline%
}%
\SNIP{Hybrids-Paper-Statements:thm:fo-env-axioms-def-1}{%
\isa{\isaconst{fo{\isacharunderscore}{\kern0pt}env{\isacharunderscore}{\kern0pt}axioms}\ \isavar{W}\ \isavar{ent}\ \isavar{Dm}\ \isavar{Eq}\ \isavar{Ep}\ \isavar{ehC}\ \isavar{etC}\ \isavar{E{\isadigit{0}}{\isachardot}{\kern0pt}{\isadigit{0}}}\ \isavar{Cn}\ {\isasymequiv}\ {\isacharparenleft}{\kern0pt}{\isacharparenleft}{\kern0pt}{\isacharparenleft}{\kern0pt}{\isacharparenleft}{\kern0pt}{\isasymforall}\isabound{g}\ \isabound{x}\ \isabound{e}{\isachardot}{\kern0pt}\ \isabound{g}\ {\isasymdownharpoonleft}\ \isavar{Ep}\ \isabound{x}\ \isabound{e}\ {\isacharequal}{\kern0pt}\ \isavar{Ep}\ {\isacharparenleft}{\kern0pt}\isabound{g}\ {\isasymdownharpoonleft}\ \isabound{x}{\isacharparenright}{\kern0pt}\ {\isacharparenleft}{\kern0pt}\isabound{g}\ {\isasymdownharpoonleft}\ \isabound{e}{\isacharparenright}{\kern0pt}{\isacharparenright}{\kern0pt}\ {\isasymand}\ {\isacharparenleft}{\kern0pt}{\isasymforall}\isabound{x}\ \isabound{e}{\isachardot}{\kern0pt}\ \isavar{W}\ {\isacharparenleft}{\kern0pt}\isavar{Ep}\ \isabound{x}\ \isabound{e}{\isacharparenright}{\kern0pt}\ {\isacharequal}{\kern0pt}\ {\isacharparenleft}{\kern0pt}\isavar{W}\ \isabound{x}\ {\isasymand}\ \isavar{W}\ \isabound{e}{\isacharparenright}{\kern0pt}{\isacharparenright}{\kern0pt}{\isacharparenright}{\kern0pt}\ {\isasymand}\ {\isacharparenleft}{\kern0pt}{\isasymforall}\isabound{g}{\isachardot}{\kern0pt}\ \isabound{g}\ {\isasymdownharpoonleft}\ \isavar{ehC}\ {\isacharequal}{\kern0pt}\ \isavar{ehC}{\isacharparenright}{\kern0pt}\ {\isasymand}\ {\isacharparenleft}{\kern0pt}{\isasymforall}\isabound{g}{\isachardot}{\kern0pt}\ \isabound{g}\ {\isasymdownharpoonleft}\ \isavar{etC}\ {\isacharequal}{\kern0pt}\ \isavar{etC}{\isacharparenright}{\kern0pt}{\isacharparenright}{\kern0pt}\ {\isasymand}\ {\isacharparenleft}{\kern0pt}{\isacharparenleft}{\kern0pt}{\isasymforall}\isabound{g}{\isachardot}{\kern0pt}\ \isabound{g}\ {\isasymdownharpoonleft}\ \isavar{E{\isadigit{0}}{\isachardot}{\kern0pt}{\isadigit{0}}}\ {\isacharequal}{\kern0pt}\ \isavar{E{\isadigit{0}}{\isachardot}{\kern0pt}{\isadigit{0}}}{\isacharparenright}{\kern0pt}\ {\isasymand}\ \isavar{W}\ \isavar{ehC}{\isacharparenright}{\kern0pt}\ {\isasymand}\ \isavar{W}\ \isavar{etC}\ {\isasymand}\ {\isacharparenleft}{\kern0pt}{\isasymforall}\isabound{{\isasymGamma}}{\isachardot}{\kern0pt}\ \isavar{ent}\ \isabound{{\isasymGamma}}\ {\isacharparenleft}{\kern0pt}\isavar{Dm}\ \isavar{E{\isadigit{0}}{\isachardot}{\kern0pt}{\isadigit{0}}}{\isacharparenright}{\kern0pt}{\isacharparenright}{\kern0pt}{\isacharparenright}{\kern0pt}\ {\isasymand}\ {\isacharparenleft}{\kern0pt}{\isacharparenleft}{\kern0pt}{\isacharparenleft}{\kern0pt}{\isasymforall}\isabound{{\isasymGamma}}\ \isabound{x}\ \isabound{e}{\isachardot}{\kern0pt}\ \isavar{ent}\ \isabound{{\isasymGamma}}\ {\isacharparenleft}{\kern0pt}\isavar{Dm}\ \isabound{x}{\isacharparenright}{\kern0pt}\ {\isasymlongrightarrow}\ \isavar{ent}\ \isabound{{\isasymGamma}}\ {\isacharparenleft}{\kern0pt}\isavar{Dm}\ \isabound{e}{\isacharparenright}{\kern0pt}\ {\isasymlongrightarrow}\ \isavar{ent}\ \isabound{{\isasymGamma}}\ {\isacharparenleft}{\kern0pt}\isavar{Dm}\ {\isacharparenleft}{\kern0pt}\isavar{Ep}\ \isabound{x}\ \isabound{e}{\isacharparenright}{\kern0pt}{\isacharparenright}{\kern0pt}{\isacharparenright}{\kern0pt}\ {\isasymand}\ {\isacharparenleft}{\kern0pt}{\isasymforall}\isabound{{\isasymGamma}}\ \isabound{p}{\isachardot}{\kern0pt}\ \isaconst{wfcW}\ \isavar{W}\ \isabound{{\isasymGamma}}\ {\isasymlongrightarrow}\ \isavar{ent}\ \isabound{{\isasymGamma}}\ {\isacharparenleft}{\kern0pt}\isavar{Dm}\ \isabound{p}{\isacharparenright}{\kern0pt}\ {\isasymlongrightarrow}\ \isavar{ent}\ \isabound{{\isasymGamma}}\ {\isacharparenleft}{\kern0pt}\isavar{Dm}\ {\isacharparenleft}{\kern0pt}\isaconst{rga{\isachardot}{\kern0pt}trmApp}\ \isavar{ehC}\ \isabound{p}{\isacharparenright}{\kern0pt}{\isacharparenright}{\kern0pt}{\isacharparenright}{\kern0pt}{\isacharparenright}{\kern0pt}\ {\isasymand}\ {\isacharparenleft}{\kern0pt}{\isasymforall}\isabound{{\isasymGamma}}\ \isabound{p}{\isachardot}{\kern0pt}\ \isaconst{wfcW}\ \isavar{W}\ \isabound{{\isasymGamma}}\ {\isasymlongrightarrow}\ \isavar{ent}\ \isabound{{\isasymGamma}}\ {\isacharparenleft}{\kern0pt}\isavar{Dm}\ \isabound{p}{\isacharparenright}{\kern0pt}\ {\isasymlongrightarrow}\ \isavar{ent}\ \isabound{{\isasymGamma}}\ {\isacharparenleft}{\kern0pt}\isavar{Dm}\ {\isacharparenleft}{\kern0pt}\isaconst{rga{\isachardot}{\kern0pt}trmApp}\ \isavar{etC}\ \isabound{p}{\isacharparenright}{\kern0pt}{\isacharparenright}{\kern0pt}{\isacharparenright}{\kern0pt}\ {\isasymand}\ {\isacharparenleft}{\kern0pt}{\isasymforall}\isabound{{\isasymGamma}}\ \isabound{x}\ \isabound{e}{\isachardot}{\kern0pt}\ \isaconst{wfcW}\ \isavar{W}\ \isabound{{\isasymGamma}}\ {\isasymlongrightarrow}\ \isavar{ent}\ \isabound{{\isasymGamma}}\ {\isacharparenleft}{\kern0pt}\isavar{Dm}\ \isabound{x}{\isacharparenright}{\kern0pt}\ {\isasymlongrightarrow}\ \isavar{ent}\ \isabound{{\isasymGamma}}\ {\isacharparenleft}{\kern0pt}\isavar{Dm}\ \isabound{e}{\isacharparenright}{\kern0pt}\ {\isasymlongrightarrow}\ \isavar{ent}\ \isabound{{\isasymGamma}}\ {\isacharparenleft}{\kern0pt}\isavar{Eq}\ {\isacharparenleft}{\kern0pt}\isaconst{rga{\isachardot}{\kern0pt}trmApp}\ \isavar{ehC}\ {\isacharparenleft}{\kern0pt}\isavar{Ep}\ \isabound{x}\ \isabound{e}{\isacharparenright}{\kern0pt}{\isacharparenright}{\kern0pt}\ \isabound{x}{\isacharparenright}{\kern0pt}{\isacharparenright}{\kern0pt}{\isacharparenright}{\kern0pt}\ {\isasymand}\ {\isacharparenleft}{\kern0pt}{\isacharparenleft}{\kern0pt}{\isasymforall}\isabound{{\isasymGamma}}\ \isabound{x}\ \isabound{e}{\isachardot}{\kern0pt}\ \isaconst{wfcW}\ \isavar{W}\ \isabound{{\isasymGamma}}\ {\isasymlongrightarrow}\ \isavar{ent}\ \isabound{{\isasymGamma}}\ {\isacharparenleft}{\kern0pt}\isavar{Dm}\ \isabound{x}{\isacharparenright}{\kern0pt}\ {\isasymlongrightarrow}\ \isavar{ent}\ \isabound{{\isasymGamma}}\ {\isacharparenleft}{\kern0pt}\isavar{Dm}\ \isabound{e}{\isacharparenright}{\kern0pt}\ {\isasymlongrightarrow}\ \isavar{ent}\ \isabound{{\isasymGamma}}\ {\isacharparenleft}{\kern0pt}\isavar{Eq}\ {\isacharparenleft}{\kern0pt}\isaconst{rga{\isachardot}{\kern0pt}trmApp}\ \isavar{etC}\ {\isacharparenleft}{\kern0pt}\isavar{Ep}\ \isabound{x}\ \isabound{e}{\isacharparenright}{\kern0pt}{\isacharparenright}{\kern0pt}\ \isabound{e}{\isacharparenright}{\kern0pt}{\isacharparenright}{\kern0pt}\ {\isasymand}\ {\isacharparenleft}{\kern0pt}{\isasymforall}\isabound{g}\ \isabound{b}\ \isabound{A}\ \isabound{B}{\isachardot}{\kern0pt}\ \isabound{g}\ {\isasymdownharpoonleft}\ \isavar{Cn}\ \isabound{b}\ \isabound{A}\ \isabound{B}\ {\isacharequal}{\kern0pt}\ \isavar{Cn}\ {\isacharparenleft}{\kern0pt}\isabound{g}\ {\isasymdownharpoonleft}\ \isabound{b}{\isacharparenright}{\kern0pt}\ {\isacharparenleft}{\kern0pt}\isabound{g}\ {\isasymdownharpoonleft}\ \isabound{A}{\isacharparenright}{\kern0pt}\ {\isacharparenleft}{\kern0pt}\isabound{g}\ {\isasymdownharpoonleft}\ \isabound{B}{\isacharparenright}{\kern0pt}{\isacharparenright}{\kern0pt}{\isacharparenright}{\kern0pt}\ {\isasymand}\ {\isacharparenleft}{\kern0pt}{\isasymforall}\isabound{b}\ \isabound{A}\ \isabound{B}{\isachardot}{\kern0pt}\ \isavar{W}\ {\isacharparenleft}{\kern0pt}\isavar{Cn}\ \isabound{b}\ \isabound{A}\ \isabound{B}{\isacharparenright}{\kern0pt}\ {\isacharequal}{\kern0pt}\ {\isacharparenleft}{\kern0pt}\isavar{W}\ \isabound{b}\ {\isasymand}\ \isavar{W}\ \isabound{A}\ {\isasymand}\ \isavar{W}\ \isabound{B}{\isacharparenright}{\kern0pt}{\isacharparenright}{\kern0pt}\ {\isasymand}\ {\isacharparenleft}{\kern0pt}{\isasymforall}\isabound{{\isasymGamma}}\ \isabound{b}\ \isabound{A}\ \isabound{B}{\isachardot}{\kern0pt}\ \isaconst{wfcW}\ \isavar{W}\ \isabound{{\isasymGamma}}\ {\isasymlongrightarrow}\ \isavar{ent}\ \isabound{{\isasymGamma}}\ {\isacharparenleft}{\kern0pt}\isaconst{rga{\isachardot}{\kern0pt}trmNat}\ \isabound{b}{\isacharparenright}{\kern0pt}\ {\isasymlongrightarrow}\ \isavar{ent}\ \isabound{{\isasymGamma}}\ {\isacharparenleft}{\kern0pt}\isaconst{rga{\isachardot}{\kern0pt}trmEq}\ \isabound{b}\ \isaconst{rga{\isachardot}{\kern0pt}trm{\isadigit{0}}}{\isacharparenright}{\kern0pt}\ {\isasymlongrightarrow}\ \isavar{ent}\ \isabound{{\isasymGamma}}\ {\isacharparenleft}{\kern0pt}\isavar{Dm}\ \isabound{A}{\isacharparenright}{\kern0pt}\ {\isasymlongrightarrow}\ \isavar{W}\ \isabound{B}\ {\isasymlongrightarrow}\ \isavar{ent}\ \isabound{{\isasymGamma}}\ {\isacharparenleft}{\kern0pt}\isavar{Eq}\ {\isacharparenleft}{\kern0pt}\isavar{Cn}\ \isabound{b}\ \isabound{A}\ \isabound{B}{\isacharparenright}{\kern0pt}\ \isabound{A}{\isacharparenright}{\kern0pt}{\isacharparenright}{\kern0pt}\ {\isasymand}\ {\isacharparenleft}{\kern0pt}{\isasymforall}\isabound{{\isasymGamma}}\ \isabound{b}\ \isabound{B}\ \isabound{A}{\isachardot}{\kern0pt}\ \isaconst{wfcW}\ \isavar{W}\ \isabound{{\isasymGamma}}\ {\isasymlongrightarrow}\ \isavar{ent}\ \isabound{{\isasymGamma}}\ {\isacharparenleft}{\kern0pt}\isaconst{rga{\isachardot}{\kern0pt}trmNat}\ \isabound{b}{\isacharparenright}{\kern0pt}\ {\isasymlongrightarrow}\ \isavar{ent}\ \isabound{{\isasymGamma}}\ {\isacharparenleft}{\kern0pt}\isaconst{rga{\isachardot}{\kern0pt}trmNeg}\ {\isacharparenleft}{\kern0pt}\isaconst{rga{\isachardot}{\kern0pt}trmEq}\ \isabound{b}\ \isaconst{rga{\isachardot}{\kern0pt}trm{\isadigit{0}}}{\isacharparenright}{\kern0pt}{\isacharparenright}{\kern0pt}\ {\isasymlongrightarrow}\ \isavar{ent}\ \isabound{{\isasymGamma}}\ {\isacharparenleft}{\kern0pt}\isavar{Dm}\ \isabound{B}{\isacharparenright}{\kern0pt}\ {\isasymlongrightarrow}\ \isavar{W}\ \isabound{A}\ {\isasymlongrightarrow}\ \isavar{ent}\ \isabound{{\isasymGamma}}\ {\isacharparenleft}{\kern0pt}\isavar{Eq}\ {\isacharparenleft}{\kern0pt}\isavar{Cn}\ \isabound{b}\ \isabound{A}\ \isabound{B}{\isacharparenright}{\kern0pt}\ \isabound{B}{\isacharparenright}{\kern0pt}{\isacharparenright}{\kern0pt}}%
}%
\SNIP{Hybrids-Paper-Statements:thm:fo-env-rec-def-0}{%
\isakeywordONE{thm}\isamarkupfalse%
\ fo{\isacharunderscore}{\kern0pt}env{\isacharunderscore}{\kern0pt}rec{\isacharunderscore}{\kern0pt}def%
\isanewline%
}%
\SNIP{Hybrids-Paper-Statements:thm:fo-env-rec-def-1}{%
\isa{\isaconst{fo{\isacharunderscore}{\kern0pt}env{\isacharunderscore}{\kern0pt}rec}\ \isavar{W}\ \isavar{HS}\ \isavar{ent}\ \isavar{Dm}\ \isavar{Eq}\ \isavar{Qf}\ \isavar{Ep}\ \isavar{ehC}\ \isavar{etC}\ \isavar{E{\isadigit{0}}{\isachardot}{\kern0pt}{\isadigit{0}}}\ \isavar{Cn}\ {\isasymequiv}\ \isaconst{fo{\isacharunderscore}{\kern0pt}env{\isacharunderscore}{\kern0pt}recs}\ \isavar{W}\ \isavar{HS}\ \isavar{ent}\ \isavar{Dm}\ \isavar{Eq}\ \isavar{Qf}\ \isavar{Ep}\ \isavar{ehC}\ \isavar{etC}\ \isavar{E{\isadigit{0}}{\isachardot}{\kern0pt}{\isadigit{0}}}\ \isavar{Cn}\ {\isasymand}\ \isaconst{gcalc{\isacharunderscore}{\kern0pt}sig{\isacharunderscore}{\kern0pt}nind}\ \isavar{W}\ \isavar{HS}\ \isavar{ent}}%
}%
\SNIP{Hybrids-Paper-Statements:thm:gz-adet-def-0}{%
\isakeywordONE{thm}\isamarkupfalse%
\ gz{\isacharunderscore}{\kern0pt}adet{\isacharunderscore}{\kern0pt}def%
\isanewline%
}%
\SNIP{Hybrids-Paper-Statements:thm:gz-adet-def-1}{%
\isa{\isaconst{gz{\isacharunderscore}{\kern0pt}adet}\ \isavar{mem}\ \isavar{memp}\ \isavar{mpair}\ \isavar{muni}\ \isavar{mpow}\ \isavar{mrep}\ \isavar{msep}\ \isavar{momg}\ \isavar{mch}\ \isavar{gzh}\ \isavar{gzv}\ \isavar{Adm}\ {\isasymequiv}\ \isaconst{gz{\isacharunderscore}{\kern0pt}alfp}\ \isavar{mem}\ \isavar{memp}\ \isavar{mpair}\ \isavar{muni}\ \isavar{mpow}\ \isavar{mrep}\ \isavar{msep}\ \isavar{momg}\ \isavar{mch}\ \isavar{gzh}\ \isavar{gzv}\ \isavar{Adm}\ {\isasymand}\ \isaconst{gz{\isacharunderscore}{\kern0pt}det}\ \isavar{mem}\ \isavar{memp}\ \isavar{mpair}\ \isavar{muni}\ \isavar{mpow}\ \isavar{mrep}\ \isavar{msep}\ \isavar{momg}\ \isavar{mch}\ \isavar{gzh}\ \isavar{gzv}}%
}%
\SNIP{Hybrids-Paper-Statements:thm:gz-alfp-def-0}{%
\isakeywordONE{thm}\isamarkupfalse%
\ gz{\isacharunderscore}{\kern0pt}alfp{\isacharunderscore}{\kern0pt}def%
\isanewline%
}%
\SNIP{Hybrids-Paper-Statements:thm:gz-alfp-def-1}{%
\isa{\isaconst{gz{\isacharunderscore}{\kern0pt}alfp}\ \isavar{mem}\ \isavar{memp}\ \isavar{mpair}\ \isavar{muni}\ \isavar{mpow}\ \isavar{mrep}\ \isavar{msep}\ \isavar{momg}\ \isavar{mch}\ \isavar{gzh}\ \isavar{gzv}\ \isavar{Adm}\ {\isasymequiv}\ \isaconst{gz{\isacharunderscore}{\kern0pt}fp}\ \isavar{mem}\ \isavar{memp}\ \isavar{mpair}\ \isavar{muni}\ \isavar{mpow}\ \isavar{mrep}\ \isavar{msep}\ \isavar{momg}\ \isavar{mch}\ \isavar{gzh}\ \isavar{gzv}\ {\isasymand}\ \isaconst{gz{\isacharunderscore}{\kern0pt}alfp{\isacharunderscore}{\kern0pt}axioms}\ \isavar{mem}\ \isavar{memp}\ \isavar{mpair}\ \isavar{muni}\ \isavar{mpow}\ \isavar{mrep}\ \isavar{msep}\ \isavar{momg}\ \isavar{mch}\ \isavar{gzh}\ \isavar{gzv}\ \isavar{Adm}}%
}%
\SNIP{Hybrids-Paper-Statements:thm:gz-alfp-axioms-def-0}{%
\isakeywordONE{thm}\isamarkupfalse%
\ gz{\isacharunderscore}{\kern0pt}alfp{\isacharunderscore}{\kern0pt}axioms{\isacharunderscore}{\kern0pt}def%
\isanewline%
}%
\SNIP{Hybrids-Paper-Statements:thm:gz-alfp-axioms-def-1}{%
\isa{\isaconst{gz{\isacharunderscore}{\kern0pt}alfp{\isacharunderscore}{\kern0pt}axioms}\ \isavar{mem}\ \isavar{memp}\ \isavar{mpair}\ \isavar{muni}\ \isavar{mpow}\ \isavar{mrep}\ \isavar{msep}\ \isavar{momg}\ \isavar{mch}\ \isavar{gzh}\ \isavar{gzv}\ \isavar{Adm}\ {\isasymequiv}\ {\isacharparenleft}{\kern0pt}{\isasymforall}\isabound{H}\ \isabound{V}\ \isabound{{\isasymrho}}\ \isabound{t}\ \isabound{w}{\isachardot}{\kern0pt}\ \isavar{Adm}\ \isabound{H}\ \isabound{V}\ {\isasymlongrightarrow}\ {\isacharparenleft}{\kern0pt}{\isasymforall}\isabound{{\isasymrho}}\ \isabound{t}\ \isabound{w}{\isachardot}{\kern0pt}\ \isaconst{gzf{\isacharunderscore}{\kern0pt}frm{\isachardot}{\kern0pt}gzOpH}\ \isabound{H}\ \isabound{V}\ \isabound{{\isasymrho}}\ \isabound{t}\ \isabound{w}\ {\isasymlongrightarrow}\ \isabound{H}\ \isabound{{\isasymrho}}\ \isabound{t}\ \isabound{w}{\isacharparenright}{\kern0pt}\ {\isasymlongrightarrow}\ {\isacharparenleft}{\kern0pt}{\isasymforall}\isabound{{\isasymrho}}\ \isabound{t}\ \isabound{r}{\isachardot}{\kern0pt}\ \isaconst{gzf{\isacharunderscore}{\kern0pt}frm{\isachardot}{\kern0pt}gzOpV}\ \isavar{mem}\ \isavar{memp}\ \isavar{mpair}\ \isavar{muni}\ \isavar{mpow}\ \isavar{mrep}\ \isavar{msep}\ \isavar{momg}\ \isavar{mch}\ \isabound{H}\ \isabound{V}\ \isabound{{\isasymrho}}\ \isabound{t}\ \isabound{r}\ {\isasymlongrightarrow}\ \isabound{V}\ \isabound{{\isasymrho}}\ \isabound{t}\ \isabound{r}{\isacharparenright}{\kern0pt}\ {\isasymlongrightarrow}\ \isavar{gzh}\ \isabound{{\isasymrho}}\ \isabound{t}\ \isabound{w}\ {\isasymlongrightarrow}\ \isabound{H}\ \isabound{{\isasymrho}}\ \isabound{t}\ \isabound{w}{\isacharparenright}{\kern0pt}\ {\isasymand}\ {\isacharparenleft}{\kern0pt}{\isasymforall}\isabound{H}\ \isabound{V}\ \isabound{{\isasymrho}}\ \isabound{t}\ \isabound{r}{\isachardot}{\kern0pt}\ \isavar{Adm}\ \isabound{H}\ \isabound{V}\ {\isasymlongrightarrow}\ {\isacharparenleft}{\kern0pt}{\isasymforall}\isabound{{\isasymrho}}\ \isabound{t}\ \isabound{w}{\isachardot}{\kern0pt}\ \isaconst{gzf{\isacharunderscore}{\kern0pt}frm{\isachardot}{\kern0pt}gzOpH}\ \isabound{H}\ \isabound{V}\ \isabound{{\isasymrho}}\ \isabound{t}\ \isabound{w}\ {\isasymlongrightarrow}\ \isabound{H}\ \isabound{{\isasymrho}}\ \isabound{t}\ \isabound{w}{\isacharparenright}{\kern0pt}\ {\isasymlongrightarrow}\ {\isacharparenleft}{\kern0pt}{\isasymforall}\isabound{{\isasymrho}}\ \isabound{t}\ \isabound{r}{\isachardot}{\kern0pt}\ \isaconst{gzf{\isacharunderscore}{\kern0pt}frm{\isachardot}{\kern0pt}gzOpV}\ \isavar{mem}\ \isavar{memp}\ \isavar{mpair}\ \isavar{muni}\ \isavar{mpow}\ \isavar{mrep}\ \isavar{msep}\ \isavar{momg}\ \isavar{mch}\ \isabound{H}\ \isabound{V}\ \isabound{{\isasymrho}}\ \isabound{t}\ \isabound{r}\ {\isasymlongrightarrow}\ \isabound{V}\ \isabound{{\isasymrho}}\ \isabound{t}\ \isabound{r}{\isacharparenright}{\kern0pt}\ {\isasymlongrightarrow}\ \isavar{gzv}\ \isabound{{\isasymrho}}\ \isabound{t}\ \isabound{r}\ {\isasymlongrightarrow}\ \isabound{V}\ \isabound{{\isasymrho}}\ \isabound{t}\ \isabound{r}{\isacharparenright}{\kern0pt}}%
}%
\SNIP{Hybrids-Paper-Statements:thm:gcalc-sig-beta-def-0}{%
\isakeywordONE{thm}\isamarkupfalse%
\ gcalc{\isacharunderscore}{\kern0pt}sig{\isacharunderscore}{\kern0pt}beta{\isacharunderscore}{\kern0pt}def%
\isanewline%
}%
\SNIP{Hybrids-Paper-Statements:thm:gcalc-sig-beta-def-1}{%
\isa{\isaconst{gcalc{\isacharunderscore}{\kern0pt}sig{\isacharunderscore}{\kern0pt}beta}\ \isavar{W}\ \isavar{HS}\ \isavar{ent}\ {\isasymequiv}\ \isaconst{gcalc{\isacharunderscore}{\kern0pt}sig}\ \isavar{W}\ \isavar{HS}\ \isavar{ent}\ {\isasymand}\ \isaconst{gcalc{\isacharunderscore}{\kern0pt}sig{\isacharunderscore}{\kern0pt}beta{\isacharunderscore}{\kern0pt}axioms}\ \isavar{W}\ \isavar{HS}}%
}%
\SNIP{Hybrids-Paper-Statements:thm:gcalc-sig-beta-axioms-def-0}{%
\isakeywordONE{thm}\isamarkupfalse%
\ gcalc{\isacharunderscore}{\kern0pt}sig{\isacharunderscore}{\kern0pt}beta{\isacharunderscore}{\kern0pt}axioms{\isacharunderscore}{\kern0pt}def%
\isanewline%
}%
\SNIP{Hybrids-Paper-Statements:thm:gcalc-sig-beta-axioms-def-1}{%
\isa{\isaconst{gcalc{\isacharunderscore}{\kern0pt}sig{\isacharunderscore}{\kern0pt}beta{\isacharunderscore}{\kern0pt}axioms}\ \isavar{W}\ \isavar{HS}\ {\isasymequiv}\ {\isasymforall}\isabound{t}\ \isabound{b}{\isachardot}{\kern0pt}\ \isavar{W}\ \isabound{t}\ {\isasymlongrightarrow}\ \isavar{HS}\ {\isacharparenleft}{\kern0pt}\isaconst{rga{\isachardot}{\kern0pt}trmApp}\ {\isacharparenleft}{\kern0pt}\isactrlbold {\isasymlambda}\isabound{b}{\isacharparenright}{\kern0pt}\ \isabound{t}{\isacharparenright}{\kern0pt}\ {\isacharparenleft}{\kern0pt}\isaconst{rga{\isachardot}{\kern0pt}bsub}\ \isabound{t}\ \isabound{b}{\isacharparenright}{\kern0pt}}%
}%
\SNIP{Hybrids-Paper-Statements:thm:gfold-calc-def-0}{%
\isakeywordONE{thm}\isamarkupfalse%
\ gfold{\isacharunderscore}{\kern0pt}calc{\isacharunderscore}{\kern0pt}def%
\isanewline%
}%
\SNIP{Hybrids-Paper-Statements:thm:gfold-calc-def-1}{%
\isa{\isaconst{gfold{\isacharunderscore}{\kern0pt}calc}\ \isavar{W}\ \isavar{HS}\ \isavar{ent}\ {\isasymequiv}\ \isaconst{gcalc{\isacharunderscore}{\kern0pt}sig{\isacharunderscore}{\kern0pt}beta}\ \isavar{W}\ \isavar{HS}\ \isavar{ent}\ {\isasymand}\ \isaconst{gcalc{\isacharunderscore}{\kern0pt}sig{\isacharunderscore}{\kern0pt}nind}\ \isavar{W}\ \isavar{HS}\ \isavar{ent}}%
}%
\SNIP{Hybrids-Paper-Statements:thm:gcalc-strip-def-0}{%
\isakeywordONE{thm}\isamarkupfalse%
\ gcalc{\isacharunderscore}{\kern0pt}strip{\isacharunderscore}{\kern0pt}def%
\isanewline%
}%
\SNIP{Hybrids-Paper-Statements:thm:gcalc-strip-def-1}{%
\isa{\isaconst{gcalc{\isacharunderscore}{\kern0pt}strip}\ \isavar{ent}\ {\isasymequiv}\ \isaconst{gcalc}\ \isavar{ent}\ {\isasymand}\ \isaconst{gcalc{\isacharunderscore}{\kern0pt}strip{\isacharunderscore}{\kern0pt}axioms}\ \isavar{ent}}%
}%
\SNIP{Hybrids-Paper-Statements:thm:gcalc-strip-axioms-def-0}{%
\isakeywordONE{thm}\isamarkupfalse%
\ gcalc{\isacharunderscore}{\kern0pt}strip{\isacharunderscore}{\kern0pt}axioms{\isacharunderscore}{\kern0pt}def%
\isanewline%
}%
\SNIP{Hybrids-Paper-Statements:thm:gcalc-strip-axioms-def-1}{%
\isa{\isaconst{gcalc{\isacharunderscore}{\kern0pt}strip{\isacharunderscore}{\kern0pt}axioms}\ \isavar{ent}\ {\isasymequiv}\ {\isasymforall}\isabound{{\isasymGamma}}\ \isabound{c}{\isachardot}{\kern0pt}\ \isavar{ent}\ \isabound{{\isasymGamma}}\ \isabound{c}\ {\isasymlongrightarrow}\ \isavar{ent}\ {\isacharparenleft}{\kern0pt}\isaconst{ffilter}\ \isaconst{rga{\isachardot}{\kern0pt}wft}\ \isabound{{\isasymGamma}}{\isacharparenright}{\kern0pt}\ \isabound{c}}%
}%
\SNIP{Hybrids-Paper-Statements:thm:gmk-srcG-def-0}{%
\isakeywordONE{thm}\isamarkupfalse%
\ gmk{\isacharunderscore}{\kern0pt}srcG{\isacharunderscore}{\kern0pt}def%
\isanewline%
}%
\SNIP{Hybrids-Paper-Statements:thm:gmk-srcG-def-1}{%
\isa{\isaconst{gmk{\isacharunderscore}{\kern0pt}srcG}\ \isavar{sC}\ \isavar{sT}\ \isavar{sTE}\ \isavar{sE}\ \isavar{sEE}\ \isavar{sExt}\ \isavar{sEmp}\ \isavar{stT}\ \isavar{stO}\ \isavar{sVr}\ \isavar{eT}\ \isavar{eO}\ \isavar{tPi}\ \isavar{tLam}\ \isavar{tApp}\ \isavar{tAdm}\ \isavar{jAdm}\ \isavar{tSig}\ \isavar{tPair}\ \isavar{tE}\ \isavar{tPlus}\ \isavar{tInl}\ \isavar{tInr}\ \isavar{tD}\ \isavar{tId}\ \isavar{tRefl}\ \isavar{tFin}\ \isavar{tFinEl}\ \isavar{tFinRec}\ \isavar{tNat}\ \isavar{tZero}\ \isavar{tSuc}\ \isavar{tRec}\ {\isasymequiv}\ \isaconst{gms{\isacharunderscore}{\kern0pt}xallG}\ \isavar{sC}\ \isavar{sT}\ \isavar{sTE}\ \isavar{sE}\ \isavar{sEE}\ \isavar{sExt}\ \isavar{sEmp}\ \isavar{stT}\ \isavar{stO}\ \isavar{sVr}\ \isaconst{gml{\isacharunderscore}{\kern0pt}subT}\ \isaconst{gml{\isacharunderscore}{\kern0pt}subO}\ \isaconst{gmlV}\ \isaconst{gml{\isacharunderscore}{\kern0pt}liftT}\ \isaconst{gml{\isacharunderscore}{\kern0pt}liftO}\ \isaconst{gml{\isacharunderscore}{\kern0pt}instT}\ \isaconst{gml{\isacharunderscore}{\kern0pt}instO}\ \isaconst{gml{\isacharunderscore}{\kern0pt}inst{\isadigit{2}}O}\ \isavar{eT}\ \isavar{eO}\ \isaconst{gmlPi}\ \isaconst{gmlLam}\ \isaconst{gmlApp}\ \isavar{tPi}\ \isavar{tLam}\ \isavar{tApp}\ \isavar{tAdm}\ \isavar{jAdm}\ \isaconst{gmlSig}\ \isaconst{gmlPair}\ \isaconst{gmlSpl}\ \isaconst{gml{\isacharunderscore}{\kern0pt}mPair}\ \isavar{tSig}\ \isavar{tPair}\ \isavar{tE}\ \isaconst{gmlPlus}\ \isaconst{gmlInl}\ \isaconst{gmlInr}\ \isaconst{gmlCase}\ \isaconst{gml{\isacharunderscore}{\kern0pt}mInl}\ \isaconst{gml{\isacharunderscore}{\kern0pt}mInr}\ \isavar{tPlus}\ \isavar{tInl}\ \isavar{tInr}\ \isavar{tD}\ \isaconst{gmlId}\ \isaconst{gmlRefl}\ \isavar{tId}\ \isavar{tRefl}\ \isaconst{gmlFin}\ \isaconst{gmlFinEl}\ \isaconst{gmlFinRec}\ \isavar{tFin}\ \isavar{tFinEl}\ \isavar{tFinRec}\ \isaconst{gmlNat}\ \isaconst{gmlZero}\ \isaconst{gmlSuc}\ \isaconst{gmlRec}\ \isaconst{gml{\isacharunderscore}{\kern0pt}mSuc}\ \isavar{tNat}\ \isavar{tZero}\ \isavar{tSuc}\ \isavar{tRec}}%
}%
\SNIP{Hybrids-Paper-Statements:thm:gml-api-def-0}{%
\isakeywordONE{thm}\isamarkupfalse%
\ gml{\isacharunderscore}{\kern0pt}api{\isacharunderscore}{\kern0pt}def%
\isanewline%
}%
\SNIP{Hybrids-Paper-Statements:thm:gml-api-def-1}{%
\isa{\isaconst{gml{\isacharunderscore}{\kern0pt}api}\ \isavar{sS}\ \isavar{sEq}\ \isavar{sMem}\ \isavar{sAll}\ \isavar{W}\ \isavar{HS}\ \isavar{ent}\ \isavar{gPi}\ \isavar{gLam}\ \isavar{gApp}\ {\isasymequiv}\ \isaconst{gsetW}\ \isavar{sS}\ \isavar{sEq}\ \isavar{sMem}\ \isavar{sAll}\ \isavar{W}\ \isavar{HS}\ \isavar{ent}\ {\isasymand}\ \isaconst{gml{\isacharunderscore}{\kern0pt}api{\isacharunderscore}{\kern0pt}axioms}\ \isavar{sS}\ \isavar{sEq}\ \isavar{sMem}\ \isavar{W}\ \isavar{ent}\ \isavar{gPi}\ \isavar{gLam}\ \isavar{gApp}}%
}%
\SNIP{Hybrids-Paper-Statements:thm:gml-api-axioms-def-0}{%
\isakeywordONE{thm}\isamarkupfalse%
\ gml{\isacharunderscore}{\kern0pt}api{\isacharunderscore}{\kern0pt}axioms{\isacharunderscore}{\kern0pt}def%
\isanewline%
}%
\SNIP{Hybrids-Paper-Statements:thm:gml-api-axioms-def-1}{%
\isa{\isaconst{gml{\isacharunderscore}{\kern0pt}api{\isacharunderscore}{\kern0pt}axioms}\ \isavar{sS}\ \isavar{sEq}\ \isavar{sMem}\ \isavar{W}\ \isavar{ent}\ \isavar{gPi}\ \isavar{gLam}\ \isavar{gApp}\ {\isasymequiv}\ {\isacharparenleft}{\kern0pt}{\isacharparenleft}{\kern0pt}{\isacharparenleft}{\kern0pt}{\isasymforall}\isabound{{\isasymDelta}}\ \isabound{a}\ \isabound{b}{\isachardot}{\kern0pt}\ \isaconst{wfcW}\ \isavar{W}\ \isabound{{\isasymDelta}}\ {\isasymlongrightarrow}\ \isavar{ent}\ \isabound{{\isasymDelta}}\ {\isacharparenleft}{\kern0pt}\isavar{sS}\ \isabound{a}{\isacharparenright}{\kern0pt}\ {\isasymlongrightarrow}\ \isavar{W}\ \isabound{b}\ {\isasymlongrightarrow}\ {\isacharparenleft}{\kern0pt}{\isasymforall}\isabound{{\isasymDelta}{\isacharprime}{\kern0pt}}\ \isabound{x}{\isachardot}{\kern0pt}\ \isaconst{wfcW}\ \isavar{W}\ \isabound{{\isasymDelta}{\isacharprime}{\kern0pt}}\ {\isasymlongrightarrow}\ {\isacharparenleft}{\kern0pt}{\isasymforall}\isabound{{\isasymphi}}{\isachardot}{\kern0pt}\ \isavar{ent}\ \isabound{{\isasymDelta}}\ \isabound{{\isasymphi}}\ {\isasymlongrightarrow}\ \isavar{ent}\ \isabound{{\isasymDelta}{\isacharprime}{\kern0pt}}\ \isabound{{\isasymphi}}{\isacharparenright}{\kern0pt}\ {\isasymlongrightarrow}\ \isavar{ent}\ \isabound{{\isasymDelta}{\isacharprime}{\kern0pt}}\ {\isacharparenleft}{\kern0pt}\isavar{sS}\ \isabound{x}{\isacharparenright}{\kern0pt}\ {\isasymlongrightarrow}\ \isavar{ent}\ \isabound{{\isasymDelta}{\isacharprime}{\kern0pt}}\ {\isacharparenleft}{\kern0pt}\isavar{sMem}\ \isabound{x}\ \isabound{a}{\isacharparenright}{\kern0pt}\ {\isasymlongrightarrow}\ \isavar{ent}\ \isabound{{\isasymDelta}{\isacharprime}{\kern0pt}}\ {\isacharparenleft}{\kern0pt}\isavar{sS}\ {\isacharparenleft}{\kern0pt}\isaconst{rga{\isachardot}{\kern0pt}bsub}\ \isabound{x}\ \isabound{b}{\isacharparenright}{\kern0pt}{\isacharparenright}{\kern0pt}{\isacharparenright}{\kern0pt}\ {\isasymlongrightarrow}\ \isavar{ent}\ \isabound{{\isasymDelta}}\ {\isacharparenleft}{\kern0pt}\isavar{sS}\ {\isacharparenleft}{\kern0pt}\isavar{gPi}\ \isabound{a}\ \isabound{b}{\isacharparenright}{\kern0pt}{\isacharparenright}{\kern0pt}{\isacharparenright}{\kern0pt}\ {\isasymand}\ {\isacharparenleft}{\kern0pt}{\isasymforall}\isabound{{\isasymDelta}}\ \isabound{a}\ \isabound{b}\ \isabound{t}{\isachardot}{\kern0pt}\ \isaconst{wfcW}\ \isavar{W}\ \isabound{{\isasymDelta}}\ {\isasymlongrightarrow}\ \isavar{ent}\ \isabound{{\isasymDelta}}\ {\isacharparenleft}{\kern0pt}\isavar{sS}\ \isabound{a}{\isacharparenright}{\kern0pt}\ {\isasymlongrightarrow}\ \isavar{W}\ \isabound{b}\ {\isasymlongrightarrow}\ \isavar{W}\ \isabound{t}\ {\isasymlongrightarrow}\ {\isacharparenleft}{\kern0pt}{\isasymforall}\isabound{{\isasymDelta}{\isacharprime}{\kern0pt}}\ \isabound{x}{\isachardot}{\kern0pt}\ \isaconst{wfcW}\ \isavar{W}\ \isabound{{\isasymDelta}{\isacharprime}{\kern0pt}}\ {\isasymlongrightarrow}\ {\isacharparenleft}{\kern0pt}{\isasymforall}\isabound{{\isasymphi}}{\isachardot}{\kern0pt}\ \isavar{ent}\ \isabound{{\isasymDelta}}\ \isabound{{\isasymphi}}\ {\isasymlongrightarrow}\ \isavar{ent}\ \isabound{{\isasymDelta}{\isacharprime}{\kern0pt}}\ \isabound{{\isasymphi}}{\isacharparenright}{\kern0pt}\ {\isasymlongrightarrow}\ \isavar{ent}\ \isabound{{\isasymDelta}{\isacharprime}{\kern0pt}}\ {\isacharparenleft}{\kern0pt}\isavar{sS}\ \isabound{x}{\isacharparenright}{\kern0pt}\ {\isasymlongrightarrow}\ \isavar{ent}\ \isabound{{\isasymDelta}{\isacharprime}{\kern0pt}}\ {\isacharparenleft}{\kern0pt}\isavar{sMem}\ \isabound{x}\ \isabound{a}{\isacharparenright}{\kern0pt}\ {\isasymlongrightarrow}\ \isavar{ent}\ \isabound{{\isasymDelta}{\isacharprime}{\kern0pt}}\ {\isacharparenleft}{\kern0pt}\isavar{sS}\ {\isacharparenleft}{\kern0pt}\isaconst{rga{\isachardot}{\kern0pt}bsub}\ \isabound{x}\ \isabound{b}{\isacharparenright}{\kern0pt}{\isacharparenright}{\kern0pt}{\isacharparenright}{\kern0pt}\ {\isasymlongrightarrow}\ {\isacharparenleft}{\kern0pt}{\isasymforall}\isabound{{\isasymDelta}{\isacharprime}{\kern0pt}}\ \isabound{x}{\isachardot}{\kern0pt}\ \isaconst{wfcW}\ \isavar{W}\ \isabound{{\isasymDelta}{\isacharprime}{\kern0pt}}\ {\isasymlongrightarrow}\ {\isacharparenleft}{\kern0pt}{\isasymforall}\isabound{{\isasymphi}}{\isachardot}{\kern0pt}\ \isavar{ent}\ \isabound{{\isasymDelta}}\ \isabound{{\isasymphi}}\ {\isasymlongrightarrow}\ \isavar{ent}\ \isabound{{\isasymDelta}{\isacharprime}{\kern0pt}}\ \isabound{{\isasymphi}}{\isacharparenright}{\kern0pt}\ {\isasymlongrightarrow}\ \isavar{ent}\ \isabound{{\isasymDelta}{\isacharprime}{\kern0pt}}\ {\isacharparenleft}{\kern0pt}\isavar{sS}\ \isabound{x}{\isacharparenright}{\kern0pt}\ {\isasymlongrightarrow}\ \isavar{ent}\ \isabound{{\isasymDelta}{\isacharprime}{\kern0pt}}\ {\isacharparenleft}{\kern0pt}\isavar{sMem}\ \isabound{x}\ \isabound{a}{\isacharparenright}{\kern0pt}\ {\isasymlongrightarrow}\ \isavar{ent}\ \isabound{{\isasymDelta}{\isacharprime}{\kern0pt}}\ {\isacharparenleft}{\kern0pt}\isavar{sMem}\ {\isacharparenleft}{\kern0pt}\isaconst{rga{\isachardot}{\kern0pt}bsub}\ \isabound{x}\ \isabound{t}{\isacharparenright}{\kern0pt}\ {\isacharparenleft}{\kern0pt}\isaconst{rga{\isachardot}{\kern0pt}bsub}\ \isabound{x}\ \isabound{b}{\isacharparenright}{\kern0pt}{\isacharparenright}{\kern0pt}{\isacharparenright}{\kern0pt}\ {\isasymlongrightarrow}\ \isavar{ent}\ \isabound{{\isasymDelta}}\ {\isacharparenleft}{\kern0pt}\isavar{sMem}\ {\isacharparenleft}{\kern0pt}\isavar{gLam}\ \isabound{a}\ \isabound{t}{\isacharparenright}{\kern0pt}\ {\isacharparenleft}{\kern0pt}\isavar{gPi}\ \isabound{a}\ \isabound{b}{\isacharparenright}{\kern0pt}{\isacharparenright}{\kern0pt}{\isacharparenright}{\kern0pt}{\isacharparenright}{\kern0pt}\ {\isasymand}\ {\isacharparenleft}{\kern0pt}{\isasymforall}\isabound{{\isasymDelta}}\ \isabound{a}\ \isabound{b}\ \isabound{f}\ \isabound{x}{\isachardot}{\kern0pt}\ \isaconst{wfcW}\ \isavar{W}\ \isabound{{\isasymDelta}}\ {\isasymlongrightarrow}\ \isavar{ent}\ \isabound{{\isasymDelta}}\ {\isacharparenleft}{\kern0pt}\isavar{sS}\ \isabound{a}{\isacharparenright}{\kern0pt}\ {\isasymlongrightarrow}\ \isavar{W}\ \isabound{b}\ {\isasymlongrightarrow}\ {\isacharparenleft}{\kern0pt}{\isasymforall}\isabound{{\isasymDelta}{\isacharprime}{\kern0pt}}\ \isabound{x}{\isachardot}{\kern0pt}\ \isaconst{wfcW}\ \isavar{W}\ \isabound{{\isasymDelta}{\isacharprime}{\kern0pt}}\ {\isasymlongrightarrow}\ {\isacharparenleft}{\kern0pt}{\isasymforall}\isabound{{\isasymphi}}{\isachardot}{\kern0pt}\ \isavar{ent}\ \isabound{{\isasymDelta}}\ \isabound{{\isasymphi}}\ {\isasymlongrightarrow}\ \isavar{ent}\ \isabound{{\isasymDelta}{\isacharprime}{\kern0pt}}\ \isabound{{\isasymphi}}{\isacharparenright}{\kern0pt}\ {\isasymlongrightarrow}\ \isavar{ent}\ \isabound{{\isasymDelta}{\isacharprime}{\kern0pt}}\ {\isacharparenleft}{\kern0pt}\isavar{sS}\ \isabound{x}{\isacharparenright}{\kern0pt}\ {\isasymlongrightarrow}\ \isavar{ent}\ \isabound{{\isasymDelta}{\isacharprime}{\kern0pt}}\ {\isacharparenleft}{\kern0pt}\isavar{sMem}\ \isabound{x}\ \isabound{a}{\isacharparenright}{\kern0pt}\ {\isasymlongrightarrow}\ \isavar{ent}\ \isabound{{\isasymDelta}{\isacharprime}{\kern0pt}}\ {\isacharparenleft}{\kern0pt}\isavar{sS}\ {\isacharparenleft}{\kern0pt}\isaconst{rga{\isachardot}{\kern0pt}bsub}\ \isabound{x}\ \isabound{b}{\isacharparenright}{\kern0pt}{\isacharparenright}{\kern0pt}{\isacharparenright}{\kern0pt}\ {\isasymlongrightarrow}\ \isavar{ent}\ \isabound{{\isasymDelta}}\ {\isacharparenleft}{\kern0pt}\isavar{sMem}\ \isabound{f}\ {\isacharparenleft}{\kern0pt}\isavar{gPi}\ \isabound{a}\ \isabound{b}{\isacharparenright}{\kern0pt}{\isacharparenright}{\kern0pt}\ {\isasymlongrightarrow}\ \isavar{ent}\ \isabound{{\isasymDelta}}\ {\isacharparenleft}{\kern0pt}\isavar{sS}\ \isabound{x}{\isacharparenright}{\kern0pt}\ {\isasymlongrightarrow}\ \isavar{ent}\ \isabound{{\isasymDelta}}\ {\isacharparenleft}{\kern0pt}\isavar{sMem}\ \isabound{x}\ \isabound{a}{\isacharparenright}{\kern0pt}\ {\isasymlongrightarrow}\ \isavar{ent}\ \isabound{{\isasymDelta}}\ {\isacharparenleft}{\kern0pt}\isavar{sMem}\ {\isacharparenleft}{\kern0pt}\isavar{gApp}\ \isabound{f}\ \isabound{x}{\isacharparenright}{\kern0pt}\ {\isacharparenleft}{\kern0pt}\isaconst{rga{\isachardot}{\kern0pt}bsub}\ \isabound{x}\ \isabound{b}{\isacharparenright}{\kern0pt}{\isacharparenright}{\kern0pt}{\isacharparenright}{\kern0pt}\ {\isasymand}\ {\isacharparenleft}{\kern0pt}{\isasymforall}\isabound{{\isasymDelta}}\ \isabound{a}\ \isabound{b}\ \isabound{t}\ \isabound{x}{\isachardot}{\kern0pt}\ \isaconst{wfcW}\ \isavar{W}\ \isabound{{\isasymDelta}}\ {\isasymlongrightarrow}\ \isavar{ent}\ \isabound{{\isasymDelta}}\ {\isacharparenleft}{\kern0pt}\isavar{sS}\ \isabound{a}{\isacharparenright}{\kern0pt}\ {\isasymlongrightarrow}\ \isavar{W}\ \isabound{b}\ {\isasymlongrightarrow}\ \isavar{W}\ \isabound{t}\ {\isasymlongrightarrow}\ {\isacharparenleft}{\kern0pt}{\isasymforall}\isabound{{\isasymDelta}{\isacharprime}{\kern0pt}}\ \isabound{x}{\isachardot}{\kern0pt}\ \isaconst{wfcW}\ \isavar{W}\ \isabound{{\isasymDelta}{\isacharprime}{\kern0pt}}\ {\isasymlongrightarrow}\ {\isacharparenleft}{\kern0pt}{\isasymforall}\isabound{{\isasymphi}}{\isachardot}{\kern0pt}\ \isavar{ent}\ \isabound{{\isasymDelta}}\ \isabound{{\isasymphi}}\ {\isasymlongrightarrow}\ \isavar{ent}\ \isabound{{\isasymDelta}{\isacharprime}{\kern0pt}}\ \isabound{{\isasymphi}}{\isacharparenright}{\kern0pt}\ {\isasymlongrightarrow}\ \isavar{ent}\ \isabound{{\isasymDelta}{\isacharprime}{\kern0pt}}\ {\isacharparenleft}{\kern0pt}\isavar{sS}\ \isabound{x}{\isacharparenright}{\kern0pt}\ {\isasymlongrightarrow}\ \isavar{ent}\ \isabound{{\isasymDelta}{\isacharprime}{\kern0pt}}\ {\isacharparenleft}{\kern0pt}\isavar{sMem}\ \isabound{x}\ \isabound{a}{\isacharparenright}{\kern0pt}\ {\isasymlongrightarrow}\ \isavar{ent}\ \isabound{{\isasymDelta}{\isacharprime}{\kern0pt}}\ {\isacharparenleft}{\kern0pt}\isavar{sS}\ {\isacharparenleft}{\kern0pt}\isaconst{rga{\isachardot}{\kern0pt}bsub}\ \isabound{x}\ \isabound{b}{\isacharparenright}{\kern0pt}{\isacharparenright}{\kern0pt}{\isacharparenright}{\kern0pt}\ {\isasymlongrightarrow}\ {\isacharparenleft}{\kern0pt}{\isasymforall}\isabound{{\isasymDelta}{\isacharprime}{\kern0pt}}\ \isabound{x}{\isachardot}{\kern0pt}\ \isaconst{wfcW}\ \isavar{W}\ \isabound{{\isasymDelta}{\isacharprime}{\kern0pt}}\ {\isasymlongrightarrow}\ {\isacharparenleft}{\kern0pt}{\isasymforall}\isabound{{\isasymphi}}{\isachardot}{\kern0pt}\ \isavar{ent}\ \isabound{{\isasymDelta}}\ \isabound{{\isasymphi}}\ {\isasymlongrightarrow}\ \isavar{ent}\ \isabound{{\isasymDelta}{\isacharprime}{\kern0pt}}\ \isabound{{\isasymphi}}{\isacharparenright}{\kern0pt}\ {\isasymlongrightarrow}\ \isavar{ent}\ \isabound{{\isasymDelta}{\isacharprime}{\kern0pt}}\ {\isacharparenleft}{\kern0pt}\isavar{sS}\ \isabound{x}{\isacharparenright}{\kern0pt}\ {\isasymlongrightarrow}\ \isavar{ent}\ \isabound{{\isasymDelta}{\isacharprime}{\kern0pt}}\ {\isacharparenleft}{\kern0pt}\isavar{sMem}\ \isabound{x}\ \isabound{a}{\isacharparenright}{\kern0pt}\ {\isasymlongrightarrow}\ \isavar{ent}\ \isabound{{\isasymDelta}{\isacharprime}{\kern0pt}}\ {\isacharparenleft}{\kern0pt}\isavar{sMem}\ {\isacharparenleft}{\kern0pt}\isaconst{rga{\isachardot}{\kern0pt}bsub}\ \isabound{x}\ \isabound{t}{\isacharparenright}{\kern0pt}\ {\isacharparenleft}{\kern0pt}\isaconst{rga{\isachardot}{\kern0pt}bsub}\ \isabound{x}\ \isabound{b}{\isacharparenright}{\kern0pt}{\isacharparenright}{\kern0pt}{\isacharparenright}{\kern0pt}\ {\isasymlongrightarrow}\ \isavar{ent}\ \isabound{{\isasymDelta}}\ {\isacharparenleft}{\kern0pt}\isavar{sS}\ \isabound{x}{\isacharparenright}{\kern0pt}\ {\isasymlongrightarrow}\ \isavar{ent}\ \isabound{{\isasymDelta}}\ {\isacharparenleft}{\kern0pt}\isavar{sMem}\ \isabound{x}\ \isabound{a}{\isacharparenright}{\kern0pt}\ {\isasymlongrightarrow}\ \isavar{ent}\ \isabound{{\isasymDelta}}\ {\isacharparenleft}{\kern0pt}\isavar{sEq}\ {\isacharparenleft}{\kern0pt}\isavar{gApp}\ {\isacharparenleft}{\kern0pt}\isavar{gLam}\ \isabound{a}\ \isabound{t}{\isacharparenright}{\kern0pt}\ \isabound{x}{\isacharparenright}{\kern0pt}\ {\isacharparenleft}{\kern0pt}\isaconst{rga{\isachardot}{\kern0pt}bsub}\ \isabound{x}\ \isabound{t}{\isacharparenright}{\kern0pt}{\isacharparenright}{\kern0pt}{\isacharparenright}{\kern0pt}{\isacharparenright}{\kern0pt}\ {\isasymand}\ {\isacharparenleft}{\kern0pt}{\isacharparenleft}{\kern0pt}{\isasymforall}\isabound{{\isasymDelta}}\ \isabound{a}\ \isabound{a{\isacharprime}{\kern0pt}}\ \isabound{b}\ \isabound{b{\isacharprime}{\kern0pt}}{\isachardot}{\kern0pt}\ \isaconst{wfcW}\ \isavar{W}\ \isabound{{\isasymDelta}}\ {\isasymlongrightarrow}\ \isavar{ent}\ \isabound{{\isasymDelta}}\ {\isacharparenleft}{\kern0pt}\isavar{sEq}\ \isabound{a}\ \isabound{a{\isacharprime}{\kern0pt}}{\isacharparenright}{\kern0pt}\ {\isasymlongrightarrow}\ \isavar{W}\ \isabound{b}\ {\isasymlongrightarrow}\ \isavar{W}\ \isabound{b{\isacharprime}{\kern0pt}}\ {\isasymlongrightarrow}\ {\isacharparenleft}{\kern0pt}{\isasymforall}\isabound{{\isasymDelta}{\isacharprime}{\kern0pt}}\ \isabound{x}{\isachardot}{\kern0pt}\ \isaconst{wfcW}\ \isavar{W}\ \isabound{{\isasymDelta}{\isacharprime}{\kern0pt}}\ {\isasymlongrightarrow}\ {\isacharparenleft}{\kern0pt}{\isasymforall}\isabound{{\isasymphi}}{\isachardot}{\kern0pt}\ \isavar{ent}\ \isabound{{\isasymDelta}}\ \isabound{{\isasymphi}}\ {\isasymlongrightarrow}\ \isavar{ent}\ \isabound{{\isasymDelta}{\isacharprime}{\kern0pt}}\ \isabound{{\isasymphi}}{\isacharparenright}{\kern0pt}\ {\isasymlongrightarrow}\ \isavar{ent}\ \isabound{{\isasymDelta}{\isacharprime}{\kern0pt}}\ {\isacharparenleft}{\kern0pt}\isavar{sS}\ \isabound{x}{\isacharparenright}{\kern0pt}\ {\isasymlongrightarrow}\ \isavar{ent}\ \isabound{{\isasymDelta}{\isacharprime}{\kern0pt}}\ {\isacharparenleft}{\kern0pt}\isavar{sMem}\ \isabound{x}\ \isabound{a}{\isacharparenright}{\kern0pt}\ {\isasymlongrightarrow}\ \isavar{ent}\ \isabound{{\isasymDelta}{\isacharprime}{\kern0pt}}\ {\isacharparenleft}{\kern0pt}\isavar{sS}\ {\isacharparenleft}{\kern0pt}\isaconst{rga{\isachardot}{\kern0pt}bsub}\ \isabound{x}\ \isabound{b}{\isacharparenright}{\kern0pt}{\isacharparenright}{\kern0pt}{\isacharparenright}{\kern0pt}\ {\isasymlongrightarrow}\ {\isacharparenleft}{\kern0pt}{\isasymforall}\isabound{{\isasymDelta}{\isacharprime}{\kern0pt}}\ \isabound{x}{\isachardot}{\kern0pt}\ \isaconst{wfcW}\ \isavar{W}\ \isabound{{\isasymDelta}{\isacharprime}{\kern0pt}}\ {\isasymlongrightarrow}\ {\isacharparenleft}{\kern0pt}{\isasymforall}\isabound{{\isasymphi}}{\isachardot}{\kern0pt}\ \isavar{ent}\ \isabound{{\isasymDelta}}\ \isabound{{\isasymphi}}\ {\isasymlongrightarrow}\ \isavar{ent}\ \isabound{{\isasymDelta}{\isacharprime}{\kern0pt}}\ \isabound{{\isasymphi}}{\isacharparenright}{\kern0pt}\ {\isasymlongrightarrow}\ \isavar{ent}\ \isabound{{\isasymDelta}{\isacharprime}{\kern0pt}}\ {\isacharparenleft}{\kern0pt}\isavar{sS}\ \isabound{x}{\isacharparenright}{\kern0pt}\ {\isasymlongrightarrow}\ \isavar{ent}\ \isabound{{\isasymDelta}{\isacharprime}{\kern0pt}}\ {\isacharparenleft}{\kern0pt}\isavar{sMem}\ \isabound{x}\ \isabound{a{\isacharprime}{\kern0pt}}{\isacharparenright}{\kern0pt}\ {\isasymlongrightarrow}\ \isavar{ent}\ \isabound{{\isasymDelta}{\isacharprime}{\kern0pt}}\ {\isacharparenleft}{\kern0pt}\isavar{sS}\ {\isacharparenleft}{\kern0pt}\isaconst{rga{\isachardot}{\kern0pt}bsub}\ \isabound{x}\ \isabound{b{\isacharprime}{\kern0pt}}{\isacharparenright}{\kern0pt}{\isacharparenright}{\kern0pt}{\isacharparenright}{\kern0pt}\ {\isasymlongrightarrow}\ {\isacharparenleft}{\kern0pt}{\isasymforall}\isabound{{\isasymDelta}{\isacharprime}{\kern0pt}}\ \isabound{x}{\isachardot}{\kern0pt}\ \isaconst{wfcW}\ \isavar{W}\ \isabound{{\isasymDelta}{\isacharprime}{\kern0pt}}\ {\isasymlongrightarrow}\ {\isacharparenleft}{\kern0pt}{\isasymforall}\isabound{{\isasymphi}}{\isachardot}{\kern0pt}\ \isavar{ent}\ \isabound{{\isasymDelta}}\ \isabound{{\isasymphi}}\ {\isasymlongrightarrow}\ \isavar{ent}\ \isabound{{\isasymDelta}{\isacharprime}{\kern0pt}}\ \isabound{{\isasymphi}}{\isacharparenright}{\kern0pt}\ {\isasymlongrightarrow}\ \isavar{ent}\ \isabound{{\isasymDelta}{\isacharprime}{\kern0pt}}\ {\isacharparenleft}{\kern0pt}\isavar{sS}\ \isabound{x}{\isacharparenright}{\kern0pt}\ {\isasymlongrightarrow}\ \isavar{ent}\ \isabound{{\isasymDelta}{\isacharprime}{\kern0pt}}\ {\isacharparenleft}{\kern0pt}\isavar{sMem}\ \isabound{x}\ \isabound{a}{\isacharparenright}{\kern0pt}\ {\isasymlongrightarrow}\ \isavar{ent}\ \isabound{{\isasymDelta}{\isacharprime}{\kern0pt}}\ {\isacharparenleft}{\kern0pt}\isavar{sEq}\ {\isacharparenleft}{\kern0pt}\isaconst{rga{\isachardot}{\kern0pt}bsub}\ \isabound{x}\ \isabound{b}{\isacharparenright}{\kern0pt}\ {\isacharparenleft}{\kern0pt}\isaconst{rga{\isachardot}{\kern0pt}bsub}\ \isabound{x}\ \isabound{b{\isacharprime}{\kern0pt}}{\isacharparenright}{\kern0pt}{\isacharparenright}{\kern0pt}{\isacharparenright}{\kern0pt}\ {\isasymlongrightarrow}\ \isavar{ent}\ \isabound{{\isasymDelta}}\ {\isacharparenleft}{\kern0pt}\isavar{sEq}\ {\isacharparenleft}{\kern0pt}\isavar{gPi}\ \isabound{a}\ \isabound{b}{\isacharparenright}{\kern0pt}\ {\isacharparenleft}{\kern0pt}\isavar{gPi}\ \isabound{a{\isacharprime}{\kern0pt}}\ \isabound{b{\isacharprime}{\kern0pt}}{\isacharparenright}{\kern0pt}{\isacharparenright}{\kern0pt}{\isacharparenright}{\kern0pt}\ {\isasymand}\ {\isacharparenleft}{\kern0pt}{\isasymforall}\isabound{{\isasymDelta}}\ \isabound{a}\ \isabound{b}\ \isabound{t}\ \isabound{t{\isacharprime}{\kern0pt}}{\isachardot}{\kern0pt}\ \isaconst{wfcW}\ \isavar{W}\ \isabound{{\isasymDelta}}\ {\isasymlongrightarrow}\ \isavar{ent}\ \isabound{{\isasymDelta}}\ {\isacharparenleft}{\kern0pt}\isavar{sS}\ \isabound{a}{\isacharparenright}{\kern0pt}\ {\isasymlongrightarrow}\ \isavar{W}\ \isabound{b}\ {\isasymlongrightarrow}\ \isavar{W}\ \isabound{t}\ {\isasymlongrightarrow}\ \isavar{W}\ \isabound{t{\isacharprime}{\kern0pt}}\ {\isasymlongrightarrow}\ {\isacharparenleft}{\kern0pt}{\isasymforall}\isabound{{\isasymDelta}{\isacharprime}{\kern0pt}}\ \isabound{x}{\isachardot}{\kern0pt}\ \isaconst{wfcW}\ \isavar{W}\ \isabound{{\isasymDelta}{\isacharprime}{\kern0pt}}\ {\isasymlongrightarrow}\ {\isacharparenleft}{\kern0pt}{\isasymforall}\isabound{{\isasymphi}}{\isachardot}{\kern0pt}\ \isavar{ent}\ \isabound{{\isasymDelta}}\ \isabound{{\isasymphi}}\ {\isasymlongrightarrow}\ \isavar{ent}\ \isabound{{\isasymDelta}{\isacharprime}{\kern0pt}}\ \isabound{{\isasymphi}}{\isacharparenright}{\kern0pt}\ {\isasymlongrightarrow}\ \isavar{ent}\ \isabound{{\isasymDelta}{\isacharprime}{\kern0pt}}\ {\isacharparenleft}{\kern0pt}\isavar{sS}\ \isabound{x}{\isacharparenright}{\kern0pt}\ {\isasymlongrightarrow}\ \isavar{ent}\ \isabound{{\isasymDelta}{\isacharprime}{\kern0pt}}\ {\isacharparenleft}{\kern0pt}\isavar{sMem}\ \isabound{x}\ \isabound{a}{\isacharparenright}{\kern0pt}\ {\isasymlongrightarrow}\ \isavar{ent}\ \isabound{{\isasymDelta}{\isacharprime}{\kern0pt}}\ {\isacharparenleft}{\kern0pt}\isavar{sS}\ {\isacharparenleft}{\kern0pt}\isaconst{rga{\isachardot}{\kern0pt}bsub}\ \isabound{x}\ \isabound{b}{\isacharparenright}{\kern0pt}{\isacharparenright}{\kern0pt}{\isacharparenright}{\kern0pt}\ {\isasymlongrightarrow}\ {\isacharparenleft}{\kern0pt}{\isasymforall}\isabound{{\isasymDelta}{\isacharprime}{\kern0pt}}\ \isabound{x}{\isachardot}{\kern0pt}\ \isaconst{wfcW}\ \isavar{W}\ \isabound{{\isasymDelta}{\isacharprime}{\kern0pt}}\ {\isasymlongrightarrow}\ {\isacharparenleft}{\kern0pt}{\isasymforall}\isabound{{\isasymphi}}{\isachardot}{\kern0pt}\ \isavar{ent}\ \isabound{{\isasymDelta}}\ \isabound{{\isasymphi}}\ {\isasymlongrightarrow}\ \isavar{ent}\ \isabound{{\isasymDelta}{\isacharprime}{\kern0pt}}\ \isabound{{\isasymphi}}{\isacharparenright}{\kern0pt}\ {\isasymlongrightarrow}\ \isavar{ent}\ \isabound{{\isasymDelta}{\isacharprime}{\kern0pt}}\ {\isacharparenleft}{\kern0pt}\isavar{sS}\ \isabound{x}{\isacharparenright}{\kern0pt}\ {\isasymlongrightarrow}\ \isavar{ent}\ \isabound{{\isasymDelta}{\isacharprime}{\kern0pt}}\ {\isacharparenleft}{\kern0pt}\isavar{sMem}\ \isabound{x}\ \isabound{a}{\isacharparenright}{\kern0pt}\ {\isasymlongrightarrow}\ \isavar{ent}\ \isabound{{\isasymDelta}{\isacharprime}{\kern0pt}}\ {\isacharparenleft}{\kern0pt}\isavar{sMem}\ {\isacharparenleft}{\kern0pt}\isaconst{rga{\isachardot}{\kern0pt}bsub}\ \isabound{x}\ \isabound{t}{\isacharparenright}{\kern0pt}\ {\isacharparenleft}{\kern0pt}\isaconst{rga{\isachardot}{\kern0pt}bsub}\ \isabound{x}\ \isabound{b}{\isacharparenright}{\kern0pt}{\isacharparenright}{\kern0pt}{\isacharparenright}{\kern0pt}\ {\isasymlongrightarrow}\ {\isacharparenleft}{\kern0pt}{\isasymforall}\isabound{{\isasymDelta}{\isacharprime}{\kern0pt}}\ \isabound{x}{\isachardot}{\kern0pt}\ \isaconst{wfcW}\ \isavar{W}\ \isabound{{\isasymDelta}{\isacharprime}{\kern0pt}}\ {\isasymlongrightarrow}\ {\isacharparenleft}{\kern0pt}{\isasymforall}\isabound{{\isasymphi}}{\isachardot}{\kern0pt}\ \isavar{ent}\ \isabound{{\isasymDelta}}\ \isabound{{\isasymphi}}\ {\isasymlongrightarrow}\ \isavar{ent}\ \isabound{{\isasymDelta}{\isacharprime}{\kern0pt}}\ \isabound{{\isasymphi}}{\isacharparenright}{\kern0pt}\ {\isasymlongrightarrow}\ \isavar{ent}\ \isabound{{\isasymDelta}{\isacharprime}{\kern0pt}}\ {\isacharparenleft}{\kern0pt}\isavar{sS}\ \isabound{x}{\isacharparenright}{\kern0pt}\ {\isasymlongrightarrow}\ \isavar{ent}\ \isabound{{\isasymDelta}{\isacharprime}{\kern0pt}}\ {\isacharparenleft}{\kern0pt}\isavar{sMem}\ \isabound{x}\ \isabound{a}{\isacharparenright}{\kern0pt}\ {\isasymlongrightarrow}\ \isavar{ent}\ \isabound{{\isasymDelta}{\isacharprime}{\kern0pt}}\ {\isacharparenleft}{\kern0pt}\isavar{sMem}\ {\isacharparenleft}{\kern0pt}\isaconst{rga{\isachardot}{\kern0pt}bsub}\ \isabound{x}\ \isabound{t{\isacharprime}{\kern0pt}}{\isacharparenright}{\kern0pt}\ {\isacharparenleft}{\kern0pt}\isaconst{rga{\isachardot}{\kern0pt}bsub}\ \isabound{x}\ \isabound{b}{\isacharparenright}{\kern0pt}{\isacharparenright}{\kern0pt}{\isacharparenright}{\kern0pt}\ {\isasymlongrightarrow}\ {\isacharparenleft}{\kern0pt}{\isasymforall}\isabound{{\isasymDelta}{\isacharprime}{\kern0pt}}\ \isabound{x}{\isachardot}{\kern0pt}\ \isaconst{wfcW}\ \isavar{W}\ \isabound{{\isasymDelta}{\isacharprime}{\kern0pt}}\ {\isasymlongrightarrow}\ {\isacharparenleft}{\kern0pt}{\isasymforall}\isabound{{\isasymphi}}{\isachardot}{\kern0pt}\ \isavar{ent}\ \isabound{{\isasymDelta}}\ \isabound{{\isasymphi}}\ {\isasymlongrightarrow}\ \isavar{ent}\ \isabound{{\isasymDelta}{\isacharprime}{\kern0pt}}\ \isabound{{\isasymphi}}{\isacharparenright}{\kern0pt}\ {\isasymlongrightarrow}\ \isavar{ent}\ \isabound{{\isasymDelta}{\isacharprime}{\kern0pt}}\ {\isacharparenleft}{\kern0pt}\isavar{sS}\ \isabound{x}{\isacharparenright}{\kern0pt}\ {\isasymlongrightarrow}\ \isavar{ent}\ \isabound{{\isasymDelta}{\isacharprime}{\kern0pt}}\ {\isacharparenleft}{\kern0pt}\isavar{sMem}\ \isabound{x}\ \isabound{a}{\isacharparenright}{\kern0pt}\ {\isasymlongrightarrow}\ \isavar{ent}\ \isabound{{\isasymDelta}{\isacharprime}{\kern0pt}}\ {\isacharparenleft}{\kern0pt}\isavar{sEq}\ {\isacharparenleft}{\kern0pt}\isaconst{rga{\isachardot}{\kern0pt}bsub}\ \isabound{x}\ \isabound{t}{\isacharparenright}{\kern0pt}\ {\isacharparenleft}{\kern0pt}\isaconst{rga{\isachardot}{\kern0pt}bsub}\ \isabound{x}\ \isabound{t{\isacharprime}{\kern0pt}}{\isacharparenright}{\kern0pt}{\isacharparenright}{\kern0pt}{\isacharparenright}{\kern0pt}\ {\isasymlongrightarrow}\ \isavar{ent}\ \isabound{{\isasymDelta}}\ {\isacharparenleft}{\kern0pt}\isavar{sEq}\ {\isacharparenleft}{\kern0pt}\isavar{gLam}\ \isabound{a}\ \isabound{t}{\isacharparenright}{\kern0pt}\ {\isacharparenleft}{\kern0pt}\isavar{gLam}\ \isabound{a}\ \isabound{t{\isacharprime}{\kern0pt}}{\isacharparenright}{\kern0pt}{\isacharparenright}{\kern0pt}{\isacharparenright}{\kern0pt}{\isacharparenright}{\kern0pt}\ {\isasymand}\ {\isacharparenleft}{\kern0pt}{\isasymforall}\isabound{{\isasymDelta}}\ \isabound{a}\ \isabound{b}\ \isabound{f}{\isachardot}{\kern0pt}\ \isaconst{wfcW}\ \isavar{W}\ \isabound{{\isasymDelta}}\ {\isasymlongrightarrow}\ \isavar{ent}\ \isabound{{\isasymDelta}}\ {\isacharparenleft}{\kern0pt}\isavar{sS}\ \isabound{a}{\isacharparenright}{\kern0pt}\ {\isasymlongrightarrow}\ \isavar{W}\ \isabound{b}\ {\isasymlongrightarrow}\ {\isacharparenleft}{\kern0pt}{\isasymforall}\isabound{{\isasymDelta}{\isacharprime}{\kern0pt}}\ \isabound{x}{\isachardot}{\kern0pt}\ \isaconst{wfcW}\ \isavar{W}\ \isabound{{\isasymDelta}{\isacharprime}{\kern0pt}}\ {\isasymlongrightarrow}\ {\isacharparenleft}{\kern0pt}{\isasymforall}\isabound{{\isasymphi}}{\isachardot}{\kern0pt}\ \isavar{ent}\ \isabound{{\isasymDelta}}\ \isabound{{\isasymphi}}\ {\isasymlongrightarrow}\ \isavar{ent}\ \isabound{{\isasymDelta}{\isacharprime}{\kern0pt}}\ \isabound{{\isasymphi}}{\isacharparenright}{\kern0pt}\ {\isasymlongrightarrow}\ \isavar{ent}\ \isabound{{\isasymDelta}{\isacharprime}{\kern0pt}}\ {\isacharparenleft}{\kern0pt}\isavar{sS}\ \isabound{x}{\isacharparenright}{\kern0pt}\ {\isasymlongrightarrow}\ \isavar{ent}\ \isabound{{\isasymDelta}{\isacharprime}{\kern0pt}}\ {\isacharparenleft}{\kern0pt}\isavar{sMem}\ \isabound{x}\ \isabound{a}{\isacharparenright}{\kern0pt}\ {\isasymlongrightarrow}\ \isavar{ent}\ \isabound{{\isasymDelta}{\isacharprime}{\kern0pt}}\ {\isacharparenleft}{\kern0pt}\isavar{sS}\ {\isacharparenleft}{\kern0pt}\isaconst{rga{\isachardot}{\kern0pt}bsub}\ \isabound{x}\ \isabound{b}{\isacharparenright}{\kern0pt}{\isacharparenright}{\kern0pt}{\isacharparenright}{\kern0pt}\ {\isasymlongrightarrow}\ \isavar{ent}\ \isabound{{\isasymDelta}}\ {\isacharparenleft}{\kern0pt}\isavar{sMem}\ \isabound{f}\ {\isacharparenleft}{\kern0pt}\isavar{gPi}\ \isabound{a}\ \isabound{b}{\isacharparenright}{\kern0pt}{\isacharparenright}{\kern0pt}\ {\isasymlongrightarrow}\ \isavar{ent}\ \isabound{{\isasymDelta}}\ {\isacharparenleft}{\kern0pt}\isavar{sEq}\ {\isacharparenleft}{\kern0pt}\isavar{gLam}\ \isabound{a}\ {\isacharparenleft}{\kern0pt}\isavar{gApp}\ {\isacharparenleft}{\kern0pt}\isaconst{lift}\ {\isadigit{0}}\ {\isacharparenleft}{\kern0pt}\isaconst{Suc}\ {\isadigit{0}}{\isacharparenright}{\kern0pt}\ \isabound{f}{\isacharparenright}{\kern0pt}\ \isactrlbold v\isactrlsub {\isadigit{0}}{\isacharparenright}{\kern0pt}{\isacharparenright}{\kern0pt}\ \isabound{f}{\isacharparenright}{\kern0pt}{\isacharparenright}{\kern0pt}\ {\isasymand}\ {\isacharparenleft}{\kern0pt}{\isasymforall}\isabound{{\isasymDelta}}\ \isabound{f}\ \isabound{f{\isacharprime}{\kern0pt}}\ \isabound{x}\ \isabound{x{\isacharprime}{\kern0pt}}{\isachardot}{\kern0pt}\ \isavar{ent}\ \isabound{{\isasymDelta}}\ {\isacharparenleft}{\kern0pt}\isavar{sEq}\ \isabound{f}\ \isabound{f{\isacharprime}{\kern0pt}}{\isacharparenright}{\kern0pt}\ {\isasymlongrightarrow}\ \isavar{ent}\ \isabound{{\isasymDelta}}\ {\isacharparenleft}{\kern0pt}\isavar{sEq}\ \isabound{x}\ \isabound{x{\isacharprime}{\kern0pt}}{\isacharparenright}{\kern0pt}\ {\isasymlongrightarrow}\ \isavar{ent}\ \isabound{{\isasymDelta}}\ {\isacharparenleft}{\kern0pt}\isavar{sS}\ {\isacharparenleft}{\kern0pt}\isavar{gApp}\ \isabound{f}\ \isabound{x}{\isacharparenright}{\kern0pt}{\isacharparenright}{\kern0pt}\ {\isasymlongrightarrow}\ \isavar{ent}\ \isabound{{\isasymDelta}}\ {\isacharparenleft}{\kern0pt}\isavar{sEq}\ {\isacharparenleft}{\kern0pt}\isavar{gApp}\ \isabound{f}\ \isabound{x}{\isacharparenright}{\kern0pt}\ {\isacharparenleft}{\kern0pt}\isavar{gApp}\ \isabound{f{\isacharprime}{\kern0pt}}\ \isabound{x{\isacharprime}{\kern0pt}}{\isacharparenright}{\kern0pt}{\isacharparenright}{\kern0pt}{\isacharparenright}{\kern0pt}}%
}%
\SNIP{Hybrids-Paper-Statements:thm:gml-fu-def-0}{%
\isakeywordONE{thm}\isamarkupfalse%
\ gml{\isacharunderscore}{\kern0pt}fu{\isacharunderscore}{\kern0pt}def%
\isanewline%
}%
\SNIP{Hybrids-Paper-Statements:thm:gml-fu-def-1}{%
\isa{\isaconst{gml{\isacharunderscore}{\kern0pt}fu}\ \isavar{sS}\ \isavar{sEq}\ \isavar{sMem}\ \isavar{sAll}\ \isavar{W}\ \isavar{HS}\ \isavar{ent}\ \isavar{gPi}\ \isavar{gSig}\ \isavar{gPlus}\ \isavar{gId}\ \isavar{gFin}\ \isavar{gNat}\ \isavar{gLam}\ \isavar{gApp}\ \isavar{gPair}\ \isavar{gSpl}\ \isavar{gInl}\ \isavar{gInr}\ \isavar{gCase}\ \isavar{gRefl}\ \isavar{gFinEl}\ \isavar{gFinRec}\ \isavar{gZero}\ \isavar{gSuc}\ \isavar{gRec}\ \isavar{gBase}\ \isavar{gU}\ {\isasymequiv}\ \isaconst{gml{\isacharunderscore}{\kern0pt}ufsig}\ \isavar{sS}\ \isavar{sEq}\ \isavar{sMem}\ \isavar{sAll}\ \isavar{W}\ \isavar{HS}\ \isavar{ent}\ \isavar{gPi}\ \isavar{gSig}\ \isavar{gPlus}\ \isavar{gId}\ \isavar{gFin}\ \isavar{gNat}\ \isavar{gLam}\ \isavar{gApp}\ \isavar{gPair}\ \isavar{gSpl}\ \isavar{gInl}\ \isavar{gInr}\ \isavar{gCase}\ \isavar{gRefl}\ \isavar{gFinEl}\ \isavar{gFinRec}\ \isavar{gZero}\ \isavar{gSuc}\ \isavar{gRec}\ \isavar{gU}\ {\isasymand}\ \isaconst{gml{\isacharunderscore}{\kern0pt}fu{\isacharunderscore}{\kern0pt}axioms}\ \isavar{sS}\ \isavar{sMem}\ \isavar{W}\ \isavar{ent}\ \isavar{gPi}\ \isavar{gSig}\ \isavar{gPlus}\ \isavar{gId}\ \isavar{gFin}\ \isavar{gBase}\ \isavar{gU}}%
}%
\SNIP{Hybrids-Paper-Statements:thm:gml-fu-axioms-def-0}{%
\isakeywordONE{thm}\isamarkupfalse%
\ gml{\isacharunderscore}{\kern0pt}fu{\isacharunderscore}{\kern0pt}axioms{\isacharunderscore}{\kern0pt}def%
\isanewline%
}%
\SNIP{Hybrids-Paper-Statements:thm:gml-fu-axioms-def-1}{%
\isa{\isaconst{gml{\isacharunderscore}{\kern0pt}fu{\isacharunderscore}{\kern0pt}axioms}\ \isavar{sS}\ \isavar{sMem}\ \isavar{W}\ \isavar{ent}\ \isavar{gPi}\ \isavar{gSig}\ \isavar{gPlus}\ \isavar{gId}\ \isavar{gFin}\ \isavar{gBase}\ \isavar{gU}\ {\isasymequiv}\ {\isacharparenleft}{\kern0pt}{\isacharparenleft}{\kern0pt}{\isasymforall}\isabound{{\isasymDelta}}{\isachardot}{\kern0pt}\ \isaconst{wfcW}\ \isavar{W}\ \isabound{{\isasymDelta}}\ {\isasymlongrightarrow}\ {\isacharparenleft}{\kern0pt}{\isasymforall}\isabound{{\isasymphi}}{\isachardot}{\kern0pt}\ \isavar{ent}\ \isavar{gBase}\ \isabound{{\isasymphi}}\ {\isasymlongrightarrow}\ \isavar{ent}\ \isabound{{\isasymDelta}}\ \isabound{{\isasymphi}}{\isacharparenright}{\kern0pt}\ {\isasymlongrightarrow}\ \isavar{ent}\ \isabound{{\isasymDelta}}\ {\isacharparenleft}{\kern0pt}\isavar{sS}\ \isavar{gU}{\isacharparenright}{\kern0pt}{\isacharparenright}{\kern0pt}\ {\isasymand}\ {\isacharparenleft}{\kern0pt}{\isasymforall}\isabound{{\isasymDelta}}\ \isabound{a}\ \isabound{b}{\isachardot}{\kern0pt}\ \isaconst{wfcW}\ \isavar{W}\ \isabound{{\isasymDelta}}\ {\isasymlongrightarrow}\ {\isacharparenleft}{\kern0pt}{\isasymforall}\isabound{{\isasymphi}}{\isachardot}{\kern0pt}\ \isavar{ent}\ \isavar{gBase}\ \isabound{{\isasymphi}}\ {\isasymlongrightarrow}\ \isavar{ent}\ \isabound{{\isasymDelta}}\ \isabound{{\isasymphi}}{\isacharparenright}{\kern0pt}\ {\isasymlongrightarrow}\ \isavar{ent}\ \isabound{{\isasymDelta}}\ {\isacharparenleft}{\kern0pt}\isavar{sMem}\ \isabound{a}\ \isavar{gU}{\isacharparenright}{\kern0pt}\ {\isasymlongrightarrow}\ \isavar{W}\ \isabound{b}\ {\isasymlongrightarrow}\ {\isacharparenleft}{\kern0pt}{\isasymforall}\isabound{{\isasymDelta}{\isacharprime}{\kern0pt}}\ \isabound{x}{\isachardot}{\kern0pt}\ \isaconst{wfcW}\ \isavar{W}\ \isabound{{\isasymDelta}{\isacharprime}{\kern0pt}}\ {\isasymlongrightarrow}\ {\isacharparenleft}{\kern0pt}{\isasymforall}\isabound{{\isasymphi}}{\isachardot}{\kern0pt}\ \isavar{ent}\ \isabound{{\isasymDelta}}\ \isabound{{\isasymphi}}\ {\isasymlongrightarrow}\ \isavar{ent}\ \isabound{{\isasymDelta}{\isacharprime}{\kern0pt}}\ \isabound{{\isasymphi}}{\isacharparenright}{\kern0pt}\ {\isasymlongrightarrow}\ \isavar{ent}\ \isabound{{\isasymDelta}{\isacharprime}{\kern0pt}}\ {\isacharparenleft}{\kern0pt}\isavar{sS}\ \isabound{x}{\isacharparenright}{\kern0pt}\ {\isasymlongrightarrow}\ \isavar{ent}\ \isabound{{\isasymDelta}{\isacharprime}{\kern0pt}}\ {\isacharparenleft}{\kern0pt}\isavar{sMem}\ \isabound{x}\ \isabound{a}{\isacharparenright}{\kern0pt}\ {\isasymlongrightarrow}\ \isavar{ent}\ \isabound{{\isasymDelta}{\isacharprime}{\kern0pt}}\ {\isacharparenleft}{\kern0pt}\isavar{sMem}\ {\isacharparenleft}{\kern0pt}\isaconst{rga{\isachardot}{\kern0pt}bsub}\ \isabound{x}\ \isabound{b}{\isacharparenright}{\kern0pt}\ \isavar{gU}{\isacharparenright}{\kern0pt}{\isacharparenright}{\kern0pt}\ {\isasymlongrightarrow}\ \isavar{ent}\ \isabound{{\isasymDelta}}\ {\isacharparenleft}{\kern0pt}\isavar{sMem}\ {\isacharparenleft}{\kern0pt}\isavar{gPi}\ \isabound{a}\ \isabound{b}{\isacharparenright}{\kern0pt}\ \isavar{gU}{\isacharparenright}{\kern0pt}{\isacharparenright}{\kern0pt}\ {\isasymand}\ {\isacharparenleft}{\kern0pt}{\isasymforall}\isabound{{\isasymDelta}}\ \isabound{a}\ \isabound{b}{\isachardot}{\kern0pt}\ \isaconst{wfcW}\ \isavar{W}\ \isabound{{\isasymDelta}}\ {\isasymlongrightarrow}\ {\isacharparenleft}{\kern0pt}{\isasymforall}\isabound{{\isasymphi}}{\isachardot}{\kern0pt}\ \isavar{ent}\ \isavar{gBase}\ \isabound{{\isasymphi}}\ {\isasymlongrightarrow}\ \isavar{ent}\ \isabound{{\isasymDelta}}\ \isabound{{\isasymphi}}{\isacharparenright}{\kern0pt}\ {\isasymlongrightarrow}\ \isavar{ent}\ \isabound{{\isasymDelta}}\ {\isacharparenleft}{\kern0pt}\isavar{sMem}\ \isabound{a}\ \isavar{gU}{\isacharparenright}{\kern0pt}\ {\isasymlongrightarrow}\ \isavar{W}\ \isabound{b}\ {\isasymlongrightarrow}\ {\isacharparenleft}{\kern0pt}{\isasymforall}\isabound{{\isasymDelta}{\isacharprime}{\kern0pt}}\ \isabound{x}{\isachardot}{\kern0pt}\ \isaconst{wfcW}\ \isavar{W}\ \isabound{{\isasymDelta}{\isacharprime}{\kern0pt}}\ {\isasymlongrightarrow}\ {\isacharparenleft}{\kern0pt}{\isasymforall}\isabound{{\isasymphi}}{\isachardot}{\kern0pt}\ \isavar{ent}\ \isabound{{\isasymDelta}}\ \isabound{{\isasymphi}}\ {\isasymlongrightarrow}\ \isavar{ent}\ \isabound{{\isasymDelta}{\isacharprime}{\kern0pt}}\ \isabound{{\isasymphi}}{\isacharparenright}{\kern0pt}\ {\isasymlongrightarrow}\ \isavar{ent}\ \isabound{{\isasymDelta}{\isacharprime}{\kern0pt}}\ {\isacharparenleft}{\kern0pt}\isavar{sS}\ \isabound{x}{\isacharparenright}{\kern0pt}\ {\isasymlongrightarrow}\ \isavar{ent}\ \isabound{{\isasymDelta}{\isacharprime}{\kern0pt}}\ {\isacharparenleft}{\kern0pt}\isavar{sMem}\ \isabound{x}\ \isabound{a}{\isacharparenright}{\kern0pt}\ {\isasymlongrightarrow}\ \isavar{ent}\ \isabound{{\isasymDelta}{\isacharprime}{\kern0pt}}\ {\isacharparenleft}{\kern0pt}\isavar{sMem}\ {\isacharparenleft}{\kern0pt}\isaconst{rga{\isachardot}{\kern0pt}bsub}\ \isabound{x}\ \isabound{b}{\isacharparenright}{\kern0pt}\ \isavar{gU}{\isacharparenright}{\kern0pt}{\isacharparenright}{\kern0pt}\ {\isasymlongrightarrow}\ \isavar{ent}\ \isabound{{\isasymDelta}}\ {\isacharparenleft}{\kern0pt}\isavar{sMem}\ {\isacharparenleft}{\kern0pt}\isavar{gSig}\ \isabound{a}\ \isabound{b}{\isacharparenright}{\kern0pt}\ \isavar{gU}{\isacharparenright}{\kern0pt}{\isacharparenright}{\kern0pt}{\isacharparenright}{\kern0pt}\ {\isasymand}\ {\isacharparenleft}{\kern0pt}{\isasymforall}\isabound{{\isasymDelta}}\ \isabound{a}\ \isabound{b}{\isachardot}{\kern0pt}\ \isaconst{wfcW}\ \isavar{W}\ \isabound{{\isasymDelta}}\ {\isasymlongrightarrow}\ {\isacharparenleft}{\kern0pt}{\isasymforall}\isabound{{\isasymphi}}{\isachardot}{\kern0pt}\ \isavar{ent}\ \isavar{gBase}\ \isabound{{\isasymphi}}\ {\isasymlongrightarrow}\ \isavar{ent}\ \isabound{{\isasymDelta}}\ \isabound{{\isasymphi}}{\isacharparenright}{\kern0pt}\ {\isasymlongrightarrow}\ \isavar{ent}\ \isabound{{\isasymDelta}}\ {\isacharparenleft}{\kern0pt}\isavar{sMem}\ \isabound{a}\ \isavar{gU}{\isacharparenright}{\kern0pt}\ {\isasymlongrightarrow}\ \isavar{ent}\ \isabound{{\isasymDelta}}\ {\isacharparenleft}{\kern0pt}\isavar{sMem}\ \isabound{b}\ \isavar{gU}{\isacharparenright}{\kern0pt}\ {\isasymlongrightarrow}\ \isavar{ent}\ \isabound{{\isasymDelta}}\ {\isacharparenleft}{\kern0pt}\isavar{sMem}\ {\isacharparenleft}{\kern0pt}\isavar{gPlus}\ \isabound{a}\ \isabound{b}{\isacharparenright}{\kern0pt}\ \isavar{gU}{\isacharparenright}{\kern0pt}{\isacharparenright}{\kern0pt}\ {\isasymand}\ {\isacharparenleft}{\kern0pt}{\isasymforall}\isabound{{\isasymDelta}}\ \isabound{a}\ \isabound{x}\ \isabound{y}{\isachardot}{\kern0pt}\ \isaconst{wfcW}\ \isavar{W}\ \isabound{{\isasymDelta}}\ {\isasymlongrightarrow}\ {\isacharparenleft}{\kern0pt}{\isasymforall}\isabound{{\isasymphi}}{\isachardot}{\kern0pt}\ \isavar{ent}\ \isavar{gBase}\ \isabound{{\isasymphi}}\ {\isasymlongrightarrow}\ \isavar{ent}\ \isabound{{\isasymDelta}}\ \isabound{{\isasymphi}}{\isacharparenright}{\kern0pt}\ {\isasymlongrightarrow}\ \isavar{ent}\ \isabound{{\isasymDelta}}\ {\isacharparenleft}{\kern0pt}\isavar{sMem}\ \isabound{a}\ \isavar{gU}{\isacharparenright}{\kern0pt}\ {\isasymlongrightarrow}\ \isavar{ent}\ \isabound{{\isasymDelta}}\ {\isacharparenleft}{\kern0pt}\isavar{sMem}\ \isabound{x}\ \isabound{a}{\isacharparenright}{\kern0pt}\ {\isasymlongrightarrow}\ \isavar{ent}\ \isabound{{\isasymDelta}}\ {\isacharparenleft}{\kern0pt}\isavar{sMem}\ \isabound{y}\ \isabound{a}{\isacharparenright}{\kern0pt}\ {\isasymlongrightarrow}\ \isavar{ent}\ \isabound{{\isasymDelta}}\ {\isacharparenleft}{\kern0pt}\isavar{sMem}\ {\isacharparenleft}{\kern0pt}\isavar{gId}\ \isabound{a}\ \isabound{x}\ \isabound{y}{\isacharparenright}{\kern0pt}\ \isavar{gU}{\isacharparenright}{\kern0pt}{\isacharparenright}{\kern0pt}\ {\isasymand}\ {\isacharparenleft}{\kern0pt}{\isasymforall}\isabound{{\isasymDelta}}\ \isabound{k}{\isachardot}{\kern0pt}\ \isaconst{wfcW}\ \isavar{W}\ \isabound{{\isasymDelta}}\ {\isasymlongrightarrow}\ {\isacharparenleft}{\kern0pt}{\isasymforall}\isabound{{\isasymphi}}{\isachardot}{\kern0pt}\ \isavar{ent}\ \isavar{gBase}\ \isabound{{\isasymphi}}\ {\isasymlongrightarrow}\ \isavar{ent}\ \isabound{{\isasymDelta}}\ \isabound{{\isasymphi}}{\isacharparenright}{\kern0pt}\ {\isasymlongrightarrow}\ \isavar{ent}\ \isabound{{\isasymDelta}}\ {\isacharparenleft}{\kern0pt}\isavar{sMem}\ {\isacharparenleft}{\kern0pt}\isavar{gFin}\ \isabound{k}{\isacharparenright}{\kern0pt}\ \isavar{gU}{\isacharparenright}{\kern0pt}{\isacharparenright}{\kern0pt}}%
}%
\SNIP{Hybrids-Paper-Statements:thm:gml-jsig-def-0}{%
\isakeywordONE{thm}\isamarkupfalse%
\ gml{\isacharunderscore}{\kern0pt}jsig{\isacharunderscore}{\kern0pt}def%
\isanewline%
}%
\SNIP{Hybrids-Paper-Statements:thm:gml-jsig-def-1}{%
\isa{\isaconst{gml{\isacharunderscore}{\kern0pt}jsig}\ \isavar{sS}\ \isavar{sEq}\ \isavar{sMem}\ \isavar{sAll}\ \isavar{W}\ \isavar{HS}\ \isavar{ent}\ \isavar{cT}\ \isavar{cO}\ \isavar{jsT}\ \isavar{jsO}\ \isavar{jV}\ \isavar{jlT}\ \isavar{jlO}\ \isavar{jiT}\ \isavar{jiO}\ \isavar{ji{\isadigit{2}}O}\ \isavar{gU}\ {\isasymequiv}\ \isaconst{gsetW}\ \isavar{sS}\ \isavar{sEq}\ \isavar{sMem}\ \isavar{sAll}\ \isavar{W}\ \isavar{HS}\ \isavar{ent}\ {\isasymand}\ \isaconst{gml{\isacharunderscore}{\kern0pt}jsig{\isacharunderscore}{\kern0pt}axioms}\ \isavar{W}\ \isavar{cT}\ \isavar{cO}\ \isavar{jsT}\ \isavar{jsO}\ \isavar{jV}\ \isavar{jlT}\ \isavar{jlO}\ \isavar{jiT}\ \isavar{jiO}\ \isavar{ji{\isadigit{2}}O}\ \isavar{gU}}%
}%
\SNIP{Hybrids-Paper-Statements:thm:gml-jsig-axioms-def-0}{%
\isakeywordONE{thm}\isamarkupfalse%
\ gml{\isacharunderscore}{\kern0pt}jsig{\isacharunderscore}{\kern0pt}axioms{\isacharunderscore}{\kern0pt}def%
\isanewline%
}%
\SNIP{Hybrids-Paper-Statements:thm:gml-jsig-axioms-def-1}{%
\isa{\isaconst{gml{\isacharunderscore}{\kern0pt}jsig{\isacharunderscore}{\kern0pt}axioms}\ \isavar{W}\ \isavar{cT}\ \isavar{cO}\ \isavar{jsT}\ \isavar{jsO}\ \isavar{jV}\ \isavar{jlT}\ \isavar{jlO}\ \isavar{jiT}\ \isavar{jiO}\ \isavar{ji{\isadigit{2}}O}\ \isavar{gU}\ {\isasymequiv}\ {\isacharparenleft}{\kern0pt}{\isacharparenleft}{\kern0pt}{\isacharparenleft}{\kern0pt}{\isasymforall}\isabound{{\isasymrho}}\ \isabound{{\isasymtau}}\ \isabound{u}\ \isabound{A}{\isachardot}{\kern0pt}\ \isabound{{\isasymrho}}\ {\isasymdownharpoonleft}\ \isavar{cT}\ \isabound{{\isasymtau}}\ \isabound{u}\ \isabound{A}\ {\isacharequal}{\kern0pt}\ \isavar{cT}\ {\isacharparenleft}{\kern0pt}{\isasymlambda}\isabound{i}{\isachardot}{\kern0pt}\ \isabound{{\isasymrho}}\ {\isasymdownharpoonleft}\ \isabound{{\isasymtau}}\ \isabound{i}{\isacharparenright}{\kern0pt}\ {\isacharparenleft}{\kern0pt}\isabound{{\isasymrho}}\ {\isasymdownharpoonleft}\ \isabound{u}{\isacharparenright}{\kern0pt}\ \isabound{A}{\isacharparenright}{\kern0pt}\ {\isasymand}\ {\isacharparenleft}{\kern0pt}{\isasymforall}\isabound{{\isasymrho}}\ \isabound{{\isasymtau}}\ \isabound{u}\ \isabound{a}{\isachardot}{\kern0pt}\ \isabound{{\isasymrho}}\ {\isasymdownharpoonleft}\ \isavar{cO}\ \isabound{{\isasymtau}}\ \isabound{u}\ \isabound{a}\ {\isacharequal}{\kern0pt}\ \isavar{cO}\ {\isacharparenleft}{\kern0pt}{\isasymlambda}\isabound{i}{\isachardot}{\kern0pt}\ \isabound{{\isasymrho}}\ {\isasymdownharpoonleft}\ \isabound{{\isasymtau}}\ \isabound{i}{\isacharparenright}{\kern0pt}\ {\isacharparenleft}{\kern0pt}\isabound{{\isasymrho}}\ {\isasymdownharpoonleft}\ \isabound{u}{\isacharparenright}{\kern0pt}\ \isabound{a}{\isacharparenright}{\kern0pt}\ {\isasymand}\ {\isacharparenleft}{\kern0pt}{\isasymforall}\isabound{{\isasymtau}}\ \isabound{u}\ \isabound{{\isasymsigma}}\ \isabound{A}{\isachardot}{\kern0pt}\ \isavar{cT}\ \isabound{{\isasymtau}}\ \isabound{u}\ {\isacharparenleft}{\kern0pt}\isavar{jsT}\ \isabound{{\isasymsigma}}\ \isabound{A}{\isacharparenright}{\kern0pt}\ {\isacharequal}{\kern0pt}\ \isavar{cT}\ {\isacharparenleft}{\kern0pt}{\isasymlambda}\isabound{i}{\isachardot}{\kern0pt}\ \isavar{cO}\ \isabound{{\isasymtau}}\ \isabound{u}\ {\isacharparenleft}{\kern0pt}\isabound{{\isasymsigma}}\ \isabound{i}{\isacharparenright}{\kern0pt}{\isacharparenright}{\kern0pt}\ \isabound{u}\ \isabound{A}{\isacharparenright}{\kern0pt}{\isacharparenright}{\kern0pt}\ {\isasymand}\ {\isacharparenleft}{\kern0pt}{\isasymforall}\isabound{{\isasymtau}}\ \isabound{u}\ \isabound{{\isasymsigma}}\ \isabound{a}{\isachardot}{\kern0pt}\ \isavar{cO}\ \isabound{{\isasymtau}}\ \isabound{u}\ {\isacharparenleft}{\kern0pt}\isavar{jsO}\ \isabound{{\isasymsigma}}\ \isabound{a}{\isacharparenright}{\kern0pt}\ {\isacharequal}{\kern0pt}\ \isavar{cO}\ {\isacharparenleft}{\kern0pt}{\isasymlambda}\isabound{i}{\isachardot}{\kern0pt}\ \isavar{cO}\ \isabound{{\isasymtau}}\ \isabound{u}\ {\isacharparenleft}{\kern0pt}\isabound{{\isasymsigma}}\ \isabound{i}{\isacharparenright}{\kern0pt}{\isacharparenright}{\kern0pt}\ \isabound{u}\ \isabound{a}{\isacharparenright}{\kern0pt}\ {\isasymand}\ {\isacharparenleft}{\kern0pt}{\isasymforall}\isabound{{\isasymtau}}\ \isabound{u}\ \isabound{i}{\isachardot}{\kern0pt}\ \isavar{cO}\ \isabound{{\isasymtau}}\ \isabound{u}\ {\isacharparenleft}{\kern0pt}\isavar{jV}\ \isabound{i}{\isacharparenright}{\kern0pt}\ {\isacharequal}{\kern0pt}\ \isabound{{\isasymtau}}\ \isabound{i}{\isacharparenright}{\kern0pt}\ {\isasymand}\ {\isacharparenleft}{\kern0pt}{\isasymforall}\isabound{{\isasymtau}}\ \isabound{u}\ \isabound{A}{\isachardot}{\kern0pt}\ \isavar{cT}\ \isabound{{\isasymtau}}\ \isabound{u}\ {\isacharparenleft}{\kern0pt}\isavar{jlT}\ \isabound{A}{\isacharparenright}{\kern0pt}\ {\isacharequal}{\kern0pt}\ \isavar{cT}\ {\isacharparenleft}{\kern0pt}{\isasymlambda}\isabound{i}{\isachardot}{\kern0pt}\ \isabound{{\isasymtau}}\ {\isacharparenleft}{\kern0pt}\isaconst{Suc}\ \isabound{i}{\isacharparenright}{\kern0pt}{\isacharparenright}{\kern0pt}\ \isabound{u}\ \isabound{A}{\isacharparenright}{\kern0pt}{\isacharparenright}{\kern0pt}\ {\isasymand}\ {\isacharparenleft}{\kern0pt}{\isacharparenleft}{\kern0pt}{\isasymforall}\isabound{{\isasymtau}}\ \isabound{u}\ \isabound{a}{\isachardot}{\kern0pt}\ \isavar{cO}\ \isabound{{\isasymtau}}\ \isabound{u}\ {\isacharparenleft}{\kern0pt}\isavar{jlO}\ \isabound{a}{\isacharparenright}{\kern0pt}\ {\isacharequal}{\kern0pt}\ \isavar{cO}\ {\isacharparenleft}{\kern0pt}{\isasymlambda}\isabound{i}{\isachardot}{\kern0pt}\ \isabound{{\isasymtau}}\ {\isacharparenleft}{\kern0pt}\isaconst{Suc}\ \isabound{i}{\isacharparenright}{\kern0pt}{\isacharparenright}{\kern0pt}\ \isabound{u}\ \isabound{a}{\isacharparenright}{\kern0pt}\ {\isasymand}\ {\isacharparenleft}{\kern0pt}{\isasymforall}\isabound{{\isasymtau}}\ \isabound{u}\ \isabound{A}{\isachardot}{\kern0pt}\ {\isacharparenleft}{\kern0pt}{\isasymforall}\isabound{i}{\isachardot}{\kern0pt}\ \isavar{W}\ {\isacharparenleft}{\kern0pt}\isabound{{\isasymtau}}\ \isabound{i}{\isacharparenright}{\kern0pt}{\isacharparenright}{\kern0pt}\ {\isasymlongrightarrow}\ \isavar{W}\ \isabound{u}\ {\isasymlongrightarrow}\ \isavar{W}\ {\isacharparenleft}{\kern0pt}\isavar{cT}\ \isabound{{\isasymtau}}\ \isabound{u}\ \isabound{A}{\isacharparenright}{\kern0pt}{\isacharparenright}{\kern0pt}\ {\isasymand}\ {\isacharparenleft}{\kern0pt}{\isasymforall}\isabound{{\isasymtau}}\ \isabound{u}\ \isabound{a}{\isachardot}{\kern0pt}\ {\isacharparenleft}{\kern0pt}{\isasymforall}\isabound{i}{\isachardot}{\kern0pt}\ \isavar{W}\ {\isacharparenleft}{\kern0pt}\isabound{{\isasymtau}}\ \isabound{i}{\isacharparenright}{\kern0pt}{\isacharparenright}{\kern0pt}\ {\isasymlongrightarrow}\ \isavar{W}\ \isabound{u}\ {\isasymlongrightarrow}\ \isavar{W}\ {\isacharparenleft}{\kern0pt}\isavar{cO}\ \isabound{{\isasymtau}}\ \isabound{u}\ \isabound{a}{\isacharparenright}{\kern0pt}{\isacharparenright}{\kern0pt}{\isacharparenright}{\kern0pt}\ {\isasymand}\ {\isacharparenleft}{\kern0pt}{\isacharparenleft}{\kern0pt}{\isasymforall}\isabound{a}\ \isabound{B}{\isachardot}{\kern0pt}\ \isavar{jiT}\ \isabound{a}\ \isabound{B}\ {\isacharequal}{\kern0pt}\ \isavar{jsT}\ {\isacharparenleft}{\kern0pt}\isaconst{case{\isacharunderscore}{\kern0pt}nat}\ \isabound{a}\ \isavar{jV}{\isacharparenright}{\kern0pt}\ \isabound{B}{\isacharparenright}{\kern0pt}\ {\isasymand}\ {\isacharparenleft}{\kern0pt}{\isasymforall}\isabound{a}\ \isabound{b}{\isachardot}{\kern0pt}\ \isavar{jiO}\ \isabound{a}\ \isabound{b}\ {\isacharequal}{\kern0pt}\ \isavar{jsO}\ {\isacharparenleft}{\kern0pt}\isaconst{case{\isacharunderscore}{\kern0pt}nat}\ \isabound{a}\ \isavar{jV}{\isacharparenright}{\kern0pt}\ \isabound{b}{\isacharparenright}{\kern0pt}{\isacharparenright}{\kern0pt}\ {\isasymand}\ {\isacharparenleft}{\kern0pt}{\isasymforall}\isabound{a}\ \isabound{b}\ \isabound{d}{\isachardot}{\kern0pt}\ \isavar{ji{\isadigit{2}}O}\ \isabound{a}\ \isabound{b}\ \isabound{d}\ {\isacharequal}{\kern0pt}\ \isavar{jsO}\ {\isacharparenleft}{\kern0pt}\isaconst{case{\isacharunderscore}{\kern0pt}nat}\ \isabound{b}\ {\isacharparenleft}{\kern0pt}\isaconst{case{\isacharunderscore}{\kern0pt}nat}\ \isabound{a}\ \isavar{jV}{\isacharparenright}{\kern0pt}{\isacharparenright}{\kern0pt}\ \isabound{d}{\isacharparenright}{\kern0pt}\ {\isasymand}\ \isavar{W}\ \isavar{gU}}%
}%
\SNIP{Hybrids-Paper-Statements:thm:gml-fall-def-0}{%
\isakeywordONE{thm}\isamarkupfalse%
\ gml{\isacharunderscore}{\kern0pt}fall{\isacharunderscore}{\kern0pt}def%
\isanewline%
}%
\SNIP{Hybrids-Paper-Statements:thm:gml-fall-def-1}{%
\isa{\isaconst{gml{\isacharunderscore}{\kern0pt}fall}\ \isavar{sS}\ \isavar{sEq}\ \isavar{sMem}\ \isavar{sAll}\ \isavar{W}\ \isavar{HS}\ \isavar{ent}\ \isavar{gPi}\ \isavar{gSig}\ \isavar{gPlus}\ \isavar{gId}\ \isavar{gFin}\ \isavar{gNat}\ \isavar{gLam}\ \isavar{gApp}\ \isavar{gPair}\ \isavar{gSpl}\ \isavar{gInl}\ \isavar{gInr}\ \isavar{gCase}\ \isavar{gRefl}\ \isavar{gFinEl}\ \isavar{gFinRec}\ \isavar{gZero}\ \isavar{gSuc}\ \isavar{gRec}\ {\isasymequiv}\ \isaconst{gml{\isacharunderscore}{\kern0pt}ffall}\ \isavar{sS}\ \isavar{sEq}\ \isavar{sMem}\ \isavar{sAll}\ \isavar{W}\ \isavar{HS}\ \isavar{ent}\ \isavar{gPi}\ \isavar{gSig}\ \isavar{gPlus}\ \isavar{gId}\ \isavar{gFin}\ \isavar{gNat}\ \isavar{gLam}\ \isavar{gApp}\ \isavar{gPair}\ \isavar{gSpl}\ \isavar{gInl}\ \isavar{gInr}\ \isavar{gCase}\ \isavar{gRefl}\ \isavar{gFinEl}\ \isavar{gFinRec}\ \isavar{gZero}\ \isavar{gSuc}\ \isavar{gRec}\ {\isasymand}\ \isaconst{gml{\isacharunderscore}{\kern0pt}fnat}\ \isavar{sS}\ \isavar{sEq}\ \isavar{sMem}\ \isavar{sAll}\ \isavar{W}\ \isavar{HS}\ \isavar{ent}\ \isavar{gPi}\ \isavar{gSig}\ \isavar{gPlus}\ \isavar{gId}\ \isavar{gFin}\ \isavar{gNat}\ \isavar{gLam}\ \isavar{gApp}\ \isavar{gPair}\ \isavar{gSpl}\ \isavar{gInl}\ \isavar{gInr}\ \isavar{gCase}\ \isavar{gRefl}\ \isavar{gFinEl}\ \isavar{gFinRec}\ \isavar{gZero}\ \isavar{gSuc}\ \isavar{gRec}}%
}%
\SNIP{Hybrids-Paper-Statements:thm:gml-ffall-def-0}{%
\isakeywordONE{thm}\isamarkupfalse%
\ gml{\isacharunderscore}{\kern0pt}ffall{\isacharunderscore}{\kern0pt}def%
\isanewline%
}%
\SNIP{Hybrids-Paper-Statements:thm:gml-ffall-def-1}{%
\isa{\isaconst{gml{\isacharunderscore}{\kern0pt}ffall}\ \isavar{sS}\ \isavar{sEq}\ \isavar{sMem}\ \isavar{sAll}\ \isavar{W}\ \isavar{HS}\ \isavar{ent}\ \isavar{gPi}\ \isavar{gSig}\ \isavar{gPlus}\ \isavar{gId}\ \isavar{gFin}\ \isavar{gNat}\ \isavar{gLam}\ \isavar{gApp}\ \isavar{gPair}\ \isavar{gSpl}\ \isavar{gInl}\ \isavar{gInr}\ \isavar{gCase}\ \isavar{gRefl}\ \isavar{gFinEl}\ \isavar{gFinRec}\ \isavar{gZero}\ \isavar{gSuc}\ \isavar{gRec}\ {\isasymequiv}\ {\isacharparenleft}{\kern0pt}\isaconst{gml{\isacharunderscore}{\kern0pt}fpi}\ \isavar{sS}\ \isavar{sEq}\ \isavar{sMem}\ \isavar{sAll}\ \isavar{W}\ \isavar{HS}\ \isavar{ent}\ \isavar{gPi}\ \isavar{gSig}\ \isavar{gPlus}\ \isavar{gId}\ \isavar{gFin}\ \isavar{gNat}\ \isavar{gLam}\ \isavar{gApp}\ \isavar{gPair}\ \isavar{gSpl}\ \isavar{gInl}\ \isavar{gInr}\ \isavar{gCase}\ \isavar{gRefl}\ \isavar{gFinEl}\ \isavar{gFinRec}\ \isavar{gZero}\ \isavar{gSuc}\ \isavar{gRec}\ {\isasymand}\ \isaconst{gml{\isacharunderscore}{\kern0pt}fsg}\ \isavar{sS}\ \isavar{sEq}\ \isavar{sMem}\ \isavar{sAll}\ \isavar{W}\ \isavar{HS}\ \isavar{ent}\ \isavar{gPi}\ \isavar{gSig}\ \isavar{gPlus}\ \isavar{gId}\ \isavar{gFin}\ \isavar{gNat}\ \isavar{gLam}\ \isavar{gApp}\ \isavar{gPair}\ \isavar{gSpl}\ \isavar{gInl}\ \isavar{gInr}\ \isavar{gCase}\ \isavar{gRefl}\ \isavar{gFinEl}\ \isavar{gFinRec}\ \isavar{gZero}\ \isavar{gSuc}\ \isavar{gRec}{\isacharparenright}{\kern0pt}\ {\isasymand}\ \isaconst{gml{\isacharunderscore}{\kern0pt}fpl}\ \isavar{sS}\ \isavar{sEq}\ \isavar{sMem}\ \isavar{sAll}\ \isavar{W}\ \isavar{HS}\ \isavar{ent}\ \isavar{gPi}\ \isavar{gSig}\ \isavar{gPlus}\ \isavar{gId}\ \isavar{gFin}\ \isavar{gNat}\ \isavar{gLam}\ \isavar{gApp}\ \isavar{gPair}\ \isavar{gSpl}\ \isavar{gInl}\ \isavar{gInr}\ \isavar{gCase}\ \isavar{gRefl}\ \isavar{gFinEl}\ \isavar{gFinRec}\ \isavar{gZero}\ \isavar{gSuc}\ \isavar{gRec}\ {\isasymand}\ \isaconst{gml{\isacharunderscore}{\kern0pt}fid}\ \isavar{sS}\ \isavar{sEq}\ \isavar{sMem}\ \isavar{sAll}\ \isavar{W}\ \isavar{HS}\ \isavar{ent}\ \isavar{gPi}\ \isavar{gSig}\ \isavar{gPlus}\ \isavar{gId}\ \isavar{gFin}\ \isavar{gNat}\ \isavar{gLam}\ \isavar{gApp}\ \isavar{gPair}\ \isavar{gSpl}\ \isavar{gInl}\ \isavar{gInr}\ \isavar{gCase}\ \isavar{gRefl}\ \isavar{gFinEl}\ \isavar{gFinRec}\ \isavar{gZero}\ \isavar{gSuc}\ \isavar{gRec}\ {\isasymand}\ \isaconst{gml{\isacharunderscore}{\kern0pt}ffin}\ \isavar{sS}\ \isavar{sEq}\ \isavar{sMem}\ \isavar{sAll}\ \isavar{W}\ \isavar{HS}\ \isavar{ent}\ \isavar{gPi}\ \isavar{gSig}\ \isavar{gPlus}\ \isavar{gId}\ \isavar{gFin}\ \isavar{gNat}\ \isavar{gLam}\ \isavar{gApp}\ \isavar{gPair}\ \isavar{gSpl}\ \isavar{gInl}\ \isavar{gInr}\ \isavar{gCase}\ \isavar{gRefl}\ \isavar{gFinEl}\ \isavar{gFinRec}\ \isavar{gZero}\ \isavar{gSuc}\ \isavar{gRec}}%
}%
\SNIP{Hybrids-Paper-Statements:thm:gsetW-def-0}{%
\isakeywordONE{thm}\isamarkupfalse%
\ gsetW{\isacharunderscore}{\kern0pt}def%
\isanewline%
}%
\SNIP{Hybrids-Paper-Statements:thm:gsetW-def-1}{%
\isa{\isaconst{gsetW}\ \isavar{sS}\ \isavar{sEq}\ \isavar{sMem}\ \isavar{sAll}\ \isavar{W}\ \isavar{HS}\ \isavar{ent}\ {\isasymequiv}\ \isaconst{gset{\isacharunderscore}{\kern0pt}sigW}\ \isavar{sS}\ \isavar{sEq}\ \isavar{sMem}\ \isavar{sAll}\ \isavar{W}\ \isavar{HS}\ {\isasymand}\ \isaconst{gcalc{\isacharunderscore}{\kern0pt}sig{\isacharunderscore}{\kern0pt}beta}\ \isavar{W}\ \isavar{HS}\ \isavar{ent}\ {\isasymand}\ \isaconst{gsetW{\isacharunderscore}{\kern0pt}axioms}\ \isavar{sS}\ \isavar{sEq}\ \isavar{sMem}\ \isavar{sAll}\ \isavar{W}\ \isavar{ent}}%
}%
\SNIP{Hybrids-Paper-Statements:thm:gsetW-axioms-def-0}{%
\isakeywordONE{thm}\isamarkupfalse%
\ gsetW{\isacharunderscore}{\kern0pt}axioms{\isacharunderscore}{\kern0pt}def%
\isanewline%
}%
\SNIP{Hybrids-Paper-Statements:thm:gsetW-axioms-def-1}{%
\isa{\isaconst{gsetW{\isacharunderscore}{\kern0pt}axioms}\ \isavar{sS}\ \isavar{sEq}\ \isavar{sMem}\ \isavar{sAll}\ \isavar{W}\ \isavar{ent}\ {\isasymequiv}\ {\isacharparenleft}{\kern0pt}{\isacharparenleft}{\kern0pt}{\isacharparenleft}{\kern0pt}{\isasymforall}\isabound{{\isasymGamma}}\ \isabound{a}{\isachardot}{\kern0pt}\ \isavar{ent}\ \isabound{{\isasymGamma}}\ {\isacharparenleft}{\kern0pt}\isavar{sS}\ \isabound{a}{\isacharparenright}{\kern0pt}\ {\isasymlongrightarrow}\ \isavar{ent}\ \isabound{{\isasymGamma}}\ {\isacharparenleft}{\kern0pt}\isavar{sEq}\ \isabound{a}\ \isabound{a}{\isacharparenright}{\kern0pt}{\isacharparenright}{\kern0pt}\ {\isasymand}\ {\isacharparenleft}{\kern0pt}{\isasymforall}\isabound{{\isasymGamma}}\ \isabound{a}\ \isabound{b}{\isachardot}{\kern0pt}\ \isavar{ent}\ \isabound{{\isasymGamma}}\ {\isacharparenleft}{\kern0pt}\isavar{sEq}\ \isabound{a}\ \isabound{b}{\isacharparenright}{\kern0pt}\ {\isasymlongrightarrow}\ \isavar{ent}\ \isabound{{\isasymGamma}}\ {\isacharparenleft}{\kern0pt}\isavar{sS}\ \isabound{a}{\isacharparenright}{\kern0pt}{\isacharparenright}{\kern0pt}\ {\isasymand}\ {\isacharparenleft}{\kern0pt}{\isasymforall}\isabound{{\isasymGamma}}\ \isabound{a}\ \isabound{b}{\isachardot}{\kern0pt}\ \isavar{ent}\ \isabound{{\isasymGamma}}\ {\isacharparenleft}{\kern0pt}\isavar{sEq}\ \isabound{a}\ \isabound{b}{\isacharparenright}{\kern0pt}\ {\isasymlongrightarrow}\ \isavar{ent}\ \isabound{{\isasymGamma}}\ {\isacharparenleft}{\kern0pt}\isavar{sS}\ \isabound{b}{\isacharparenright}{\kern0pt}{\isacharparenright}{\kern0pt}{\isacharparenright}{\kern0pt}\ {\isasymand}\ {\isacharparenleft}{\kern0pt}{\isasymforall}\isabound{{\isasymGamma}}\ \isabound{a}\ \isabound{b}\ \isabound{i}\ \isabound{p}{\isachardot}{\kern0pt}\ \isavar{ent}\ \isabound{{\isasymGamma}}\ {\isacharparenleft}{\kern0pt}\isavar{sEq}\ \isabound{a}\ \isabound{b}{\isacharparenright}{\kern0pt}\ {\isasymlongrightarrow}\ \isavar{ent}\ \isabound{{\isasymGamma}}\ {\isacharparenleft}{\kern0pt}{\isacharbrackleft}{\kern0pt}\isabound{i}{\isasymZpinj}\isabound{a}{\isacharbrackright}{\kern0pt}\isabound{p}{\isacharparenright}{\kern0pt}\ {\isasymlongrightarrow}\ \isavar{W}\ \isabound{p}\ {\isasymlongrightarrow}\ \isavar{ent}\ \isabound{{\isasymGamma}}\ {\isacharparenleft}{\kern0pt}{\isacharbrackleft}{\kern0pt}\isabound{i}{\isasymZpinj}\isabound{b}{\isacharbrackright}{\kern0pt}\isabound{p}{\isacharparenright}{\kern0pt}{\isacharparenright}{\kern0pt}\ {\isasymand}\ {\isacharparenleft}{\kern0pt}{\isasymforall}\isabound{{\isasymGamma}}\ \isabound{a}\ \isabound{b}{\isachardot}{\kern0pt}\ \isavar{ent}\ \isabound{{\isasymGamma}}\ {\isacharparenleft}{\kern0pt}\isavar{sEq}\ \isabound{a}\ \isabound{b}{\isacharparenright}{\kern0pt}\ {\isasymlongrightarrow}\ \isavar{ent}\ \isabound{{\isasymGamma}}\ {\isacharparenleft}{\kern0pt}\isavar{sEq}\ \isabound{b}\ \isabound{a}{\isacharparenright}{\kern0pt}{\isacharparenright}{\kern0pt}\ {\isasymand}\ {\isacharparenleft}{\kern0pt}{\isasymforall}\isabound{{\isasymGamma}}\ \isabound{a}\ \isabound{b}{\isachardot}{\kern0pt}\ \isavar{ent}\ \isabound{{\isasymGamma}}\ {\isacharparenleft}{\kern0pt}\isavar{sS}\ \isabound{a}{\isacharparenright}{\kern0pt}\ {\isasymlongrightarrow}\ \isavar{ent}\ \isabound{{\isasymGamma}}\ {\isacharparenleft}{\kern0pt}\isavar{sS}\ \isabound{b}{\isacharparenright}{\kern0pt}\ {\isasymlongrightarrow}\ \isavar{ent}\ \isabound{{\isasymGamma}}\ {\isacharparenleft}{\kern0pt}\isaconst{rga{\isachardot}{\kern0pt}trmTypeBool}\ {\isacharparenleft}{\kern0pt}\isavar{sEq}\ \isabound{a}\ \isabound{b}{\isacharparenright}{\kern0pt}{\isacharparenright}{\kern0pt}{\isacharparenright}{\kern0pt}{\isacharparenright}{\kern0pt}\ {\isasymand}\ {\isacharparenleft}{\kern0pt}{\isacharparenleft}{\kern0pt}{\isasymforall}\isabound{{\isasymGamma}}\ \isabound{x}\ \isabound{a}{\isachardot}{\kern0pt}\ \isavar{ent}\ \isabound{{\isasymGamma}}\ {\isacharparenleft}{\kern0pt}\isavar{sS}\ \isabound{x}{\isacharparenright}{\kern0pt}\ {\isasymlongrightarrow}\ \isavar{ent}\ \isabound{{\isasymGamma}}\ {\isacharparenleft}{\kern0pt}\isavar{sS}\ \isabound{a}{\isacharparenright}{\kern0pt}\ {\isasymlongrightarrow}\ \isavar{ent}\ \isabound{{\isasymGamma}}\ {\isacharparenleft}{\kern0pt}\isaconst{rga{\isachardot}{\kern0pt}trmTypeBool}\ {\isacharparenleft}{\kern0pt}\isavar{sMem}\ \isabound{x}\ \isabound{a}{\isacharparenright}{\kern0pt}{\isacharparenright}{\kern0pt}{\isacharparenright}{\kern0pt}\ {\isasymand}\ {\isacharparenleft}{\kern0pt}{\isasymforall}\isabound{{\isasymGamma}}\ \isabound{x}\ \isabound{a}{\isachardot}{\kern0pt}\ \isavar{ent}\ \isabound{{\isasymGamma}}\ {\isacharparenleft}{\kern0pt}\isavar{sMem}\ \isabound{x}\ \isabound{a}{\isacharparenright}{\kern0pt}\ {\isasymlongrightarrow}\ \isavar{ent}\ \isabound{{\isasymGamma}}\ {\isacharparenleft}{\kern0pt}\isavar{sS}\ \isabound{a}{\isacharparenright}{\kern0pt}\ {\isasymlongrightarrow}\ \isavar{ent}\ \isabound{{\isasymGamma}}\ {\isacharparenleft}{\kern0pt}\isavar{sS}\ \isabound{x}{\isacharparenright}{\kern0pt}{\isacharparenright}{\kern0pt}\ {\isasymand}\ {\isacharparenleft}{\kern0pt}{\isasymforall}\isabound{{\isasymGamma}}\ \isabound{f}{\isachardot}{\kern0pt}\ \isavar{ent}\ {\isacharparenleft}{\kern0pt}\isavar{sS}\ \isactrlbold v\isactrlsub {\isadigit{0}}\ {\isasymtriangleright}\ {\isasymupharpoonleft}\isabound{{\isasymGamma}}{\isacharparenright}{\kern0pt}\ {\isacharparenleft}{\kern0pt}\isaconst{rga{\isachardot}{\kern0pt}trmApp}\ {\isacharparenleft}{\kern0pt}{\isasymupharpoonleft}\isabound{f}{\isacharparenright}{\kern0pt}\ \isactrlbold v\isactrlsub {\isadigit{0}}{\isacharparenright}{\kern0pt}\ {\isasymlongrightarrow}\ \isavar{ent}\ \isabound{{\isasymGamma}}\ {\isacharparenleft}{\kern0pt}\isavar{sAll}\ \isabound{f}{\isacharparenright}{\kern0pt}{\isacharparenright}{\kern0pt}{\isacharparenright}{\kern0pt}\ {\isasymand}\ {\isacharparenleft}{\kern0pt}{\isasymforall}\isabound{{\isasymGamma}}\ \isabound{f}\ \isabound{a}{\isachardot}{\kern0pt}\ \isavar{ent}\ \isabound{{\isasymGamma}}\ {\isacharparenleft}{\kern0pt}\isavar{sAll}\ \isabound{f}{\isacharparenright}{\kern0pt}\ {\isasymlongrightarrow}\ \isavar{ent}\ \isabound{{\isasymGamma}}\ {\isacharparenleft}{\kern0pt}\isavar{sS}\ \isabound{a}{\isacharparenright}{\kern0pt}\ {\isasymlongrightarrow}\ \isavar{ent}\ \isabound{{\isasymGamma}}\ {\isacharparenleft}{\kern0pt}\isaconst{rga{\isachardot}{\kern0pt}trmApp}\ \isabound{f}\ \isabound{a}{\isacharparenright}{\kern0pt}{\isacharparenright}{\kern0pt}\ {\isasymand}\ {\isacharparenleft}{\kern0pt}{\isasymforall}\isabound{{\isasymGamma}}\ \isabound{f}\ \isabound{a}{\isachardot}{\kern0pt}\ \isavar{ent}\ \isabound{{\isasymGamma}}\ {\isacharparenleft}{\kern0pt}\isaconst{rga{\isachardot}{\kern0pt}trmNeg}\ {\isacharparenleft}{\kern0pt}\isaconst{rga{\isachardot}{\kern0pt}trmApp}\ \isabound{f}\ \isabound{a}{\isacharparenright}{\kern0pt}{\isacharparenright}{\kern0pt}\ {\isasymlongrightarrow}\ \isavar{ent}\ \isabound{{\isasymGamma}}\ {\isacharparenleft}{\kern0pt}\isavar{sS}\ \isabound{a}{\isacharparenright}{\kern0pt}\ {\isasymlongrightarrow}\ \isavar{ent}\ \isabound{{\isasymGamma}}\ {\isacharparenleft}{\kern0pt}\isaconst{rga{\isachardot}{\kern0pt}trmNeg}\ {\isacharparenleft}{\kern0pt}\isavar{sAll}\ \isabound{f}{\isacharparenright}{\kern0pt}{\isacharparenright}{\kern0pt}{\isacharparenright}{\kern0pt}\ {\isasymand}\ {\isacharparenleft}{\kern0pt}{\isasymforall}\isabound{{\isasymGamma}}\ \isabound{f}\ \isabound{c}{\isachardot}{\kern0pt}\ \isavar{ent}\ \isabound{{\isasymGamma}}\ {\isacharparenleft}{\kern0pt}\isaconst{rga{\isachardot}{\kern0pt}trmNeg}\ {\isacharparenleft}{\kern0pt}\isavar{sAll}\ \isabound{f}{\isacharparenright}{\kern0pt}{\isacharparenright}{\kern0pt}\ {\isasymlongrightarrow}\ \isavar{ent}\ {\isacharparenleft}{\kern0pt}\isavar{sS}\ \isactrlbold v\isactrlsub {\isadigit{0}}\ {\isasymtriangleright}\ \isaconst{rga{\isachardot}{\kern0pt}trmNeg}\ {\isacharparenleft}{\kern0pt}\isaconst{rga{\isachardot}{\kern0pt}trmApp}\ {\isacharparenleft}{\kern0pt}{\isasymupharpoonleft}\isabound{f}{\isacharparenright}{\kern0pt}\ \isactrlbold v\isactrlsub {\isadigit{0}}{\isacharparenright}{\kern0pt}\ {\isasymtriangleright}\ {\isasymupharpoonleft}\isabound{{\isasymGamma}}{\isacharparenright}{\kern0pt}\ {\isacharparenleft}{\kern0pt}{\isasymupharpoonleft}\isabound{c}{\isacharparenright}{\kern0pt}\ {\isasymlongrightarrow}\ \isavar{ent}\ \isabound{{\isasymGamma}}\ \isabound{c}{\isacharparenright}{\kern0pt}}%
}%
\SNIP{Hybrids-Paper-Statements:thm:gml-rules-fin-def-0}{%
\isakeywordONE{thm}\isamarkupfalse%
\ gml{\isacharunderscore}{\kern0pt}rules{\isacharunderscore}{\kern0pt}fin{\isacharunderscore}{\kern0pt}def%
\isanewline%
}%
\SNIP{Hybrids-Paper-Statements:thm:gml-rules-fin-def-1}{%
\isa{\isaconst{gml{\isacharunderscore}{\kern0pt}rules{\isacharunderscore}{\kern0pt}fin}\ \isavar{Ty}\ \isavar{TyEq}\ \isavar{El}\ \isavar{ElEq}\ \isavar{Mor}\ {\isasymequiv}\ {\isacharparenleft}{\kern0pt}{\isacharparenleft}{\kern0pt}{\isacharparenleft}{\kern0pt}{\isacharparenleft}{\kern0pt}{\isacharparenleft}{\kern0pt}{\isasymforall}\isabound{{\isasymGamma}}\ \isabound{A}{\isachardot}{\kern0pt}\ \isavar{Ty}\ \isabound{{\isasymGamma}}\ \isabound{A}\ {\isasymlongrightarrow}\ \isavar{El}\ {\isacharparenleft}{\kern0pt}\isabound{A}\ {\isacharhash}{\kern0pt}\ \isabound{{\isasymGamma}}{\isacharparenright}{\kern0pt}\ {\isacharparenleft}{\kern0pt}\isaconst{gmlV}\ {\isadigit{0}}{\isacharparenright}{\kern0pt}\ {\isacharparenleft}{\kern0pt}\isaconst{gml{\isacharunderscore}{\kern0pt}liftT}\ \isabound{A}{\isacharparenright}{\kern0pt}{\isacharparenright}{\kern0pt}\ {\isasymand}\ {\isacharparenleft}{\kern0pt}{\isasymforall}\isabound{{\isasymGamma}}\ \isabound{A}{\isachardot}{\kern0pt}\ \isavar{Ty}\ \isabound{{\isasymGamma}}\ \isabound{A}\ {\isasymlongrightarrow}\ \isavar{TyEq}\ \isabound{{\isasymGamma}}\ \isabound{A}\ \isabound{A}{\isacharparenright}{\kern0pt}\ {\isasymand}\ {\isacharparenleft}{\kern0pt}{\isasymforall}\isabound{{\isasymGamma}}\ \isabound{A}\ \isabound{B}{\isachardot}{\kern0pt}\ \isavar{TyEq}\ \isabound{{\isasymGamma}}\ \isabound{A}\ \isabound{B}\ {\isasymlongrightarrow}\ \isavar{TyEq}\ \isabound{{\isasymGamma}}\ \isabound{B}\ \isabound{A}{\isacharparenright}{\kern0pt}{\isacharparenright}{\kern0pt}\ {\isasymand}\ {\isacharparenleft}{\kern0pt}{\isacharparenleft}{\kern0pt}{\isasymforall}\isabound{{\isasymGamma}}\ \isabound{A}\ \isabound{B}\ \isabound{C}{\isachardot}{\kern0pt}\ \isavar{TyEq}\ \isabound{{\isasymGamma}}\ \isabound{A}\ \isabound{B}\ {\isasymlongrightarrow}\ \isavar{TyEq}\ \isabound{{\isasymGamma}}\ \isabound{B}\ \isabound{C}\ {\isasymlongrightarrow}\ \isavar{TyEq}\ \isabound{{\isasymGamma}}\ \isabound{A}\ \isabound{C}{\isacharparenright}{\kern0pt}\ {\isasymand}\ {\isacharparenleft}{\kern0pt}{\isasymforall}\isabound{{\isasymGamma}}\ \isabound{a}\ \isabound{A}{\isachardot}{\kern0pt}\ \isavar{El}\ \isabound{{\isasymGamma}}\ \isabound{a}\ \isabound{A}\ {\isasymlongrightarrow}\ \isavar{ElEq}\ \isabound{{\isasymGamma}}\ \isabound{a}\ \isabound{a}\ \isabound{A}{\isacharparenright}{\kern0pt}{\isacharparenright}{\kern0pt}\ {\isasymand}\ {\isacharparenleft}{\kern0pt}{\isasymforall}\isabound{{\isasymGamma}}\ \isabound{a}\ \isabound{b}\ \isabound{A}{\isachardot}{\kern0pt}\ \isavar{ElEq}\ \isabound{{\isasymGamma}}\ \isabound{a}\ \isabound{b}\ \isabound{A}\ {\isasymlongrightarrow}\ \isavar{ElEq}\ \isabound{{\isasymGamma}}\ \isabound{b}\ \isabound{a}\ \isabound{A}{\isacharparenright}{\kern0pt}\ {\isasymand}\ {\isacharparenleft}{\kern0pt}{\isasymforall}\isabound{{\isasymGamma}}\ \isabound{a}\ \isabound{b}\ \isabound{A}\ \isabound{c}{\isachardot}{\kern0pt}\ \isavar{ElEq}\ \isabound{{\isasymGamma}}\ \isabound{a}\ \isabound{b}\ \isabound{A}\ {\isasymlongrightarrow}\ \isavar{ElEq}\ \isabound{{\isasymGamma}}\ \isabound{b}\ \isabound{c}\ \isabound{A}\ {\isasymlongrightarrow}\ \isavar{ElEq}\ \isabound{{\isasymGamma}}\ \isabound{a}\ \isabound{c}\ \isabound{A}{\isacharparenright}{\kern0pt}{\isacharparenright}{\kern0pt}\ {\isasymand}\ {\isacharparenleft}{\kern0pt}{\isacharparenleft}{\kern0pt}{\isasymforall}\isabound{{\isasymGamma}}\ \isabound{a}\ \isabound{A}\ \isabound{B}{\isachardot}{\kern0pt}\ \isavar{El}\ \isabound{{\isasymGamma}}\ \isabound{a}\ \isabound{A}\ {\isasymlongrightarrow}\ \isavar{TyEq}\ \isabound{{\isasymGamma}}\ \isabound{A}\ \isabound{B}\ {\isasymlongrightarrow}\ \isavar{El}\ \isabound{{\isasymGamma}}\ \isabound{a}\ \isabound{B}{\isacharparenright}{\kern0pt}\ {\isasymand}\ {\isacharparenleft}{\kern0pt}{\isasymforall}\isabound{{\isasymGamma}}\ \isabound{a}\ \isabound{b}\ \isabound{A}\ \isabound{B}{\isachardot}{\kern0pt}\ \isavar{ElEq}\ \isabound{{\isasymGamma}}\ \isabound{a}\ \isabound{b}\ \isabound{A}\ {\isasymlongrightarrow}\ \isavar{TyEq}\ \isabound{{\isasymGamma}}\ \isabound{A}\ \isabound{B}\ {\isasymlongrightarrow}\ \isavar{ElEq}\ \isabound{{\isasymGamma}}\ \isabound{a}\ \isabound{b}\ \isabound{B}{\isacharparenright}{\kern0pt}\ {\isasymand}\ {\isacharparenleft}{\kern0pt}{\isasymforall}\isabound{{\isasymDelta}}\ \isabound{{\isasymsigma}}{\isachardot}{\kern0pt}\ \isavar{Mor}\ \isabound{{\isasymDelta}}\ \isabound{{\isasymsigma}}\ {\isacharbrackleft}{\kern0pt}{\isacharbrackright}{\kern0pt}{\isacharparenright}{\kern0pt}{\isacharparenright}{\kern0pt}\ {\isasymand}\ {\isacharparenleft}{\kern0pt}{\isacharparenleft}{\kern0pt}{\isasymforall}\isabound{{\isasymGamma}}{\isachardot}{\kern0pt}\ \isavar{Mor}\ \isabound{{\isasymGamma}}\ \isaconst{gmlV}\ \isabound{{\isasymGamma}}{\isacharparenright}{\kern0pt}\ {\isasymand}\ {\isacharparenleft}{\kern0pt}{\isasymforall}\isabound{{\isasymDelta}}\ \isabound{B}{\isachardot}{\kern0pt}\ \isavar{Ty}\ \isabound{{\isasymDelta}}\ \isabound{B}\ {\isasymlongrightarrow}\ \isavar{Mor}\ {\isacharparenleft}{\kern0pt}\isabound{B}\ {\isacharhash}{\kern0pt}\ \isabound{{\isasymDelta}}{\isacharparenright}{\kern0pt}\ \isaconst{gml{\isacharunderscore}{\kern0pt}wk}\ \isabound{{\isasymDelta}}{\isacharparenright}{\kern0pt}{\isacharparenright}{\kern0pt}\ {\isasymand}\ {\isacharparenleft}{\kern0pt}{\isasymforall}\isabound{{\isasymDelta}}\ \isabound{{\isasymsigma}}\ \isabound{{\isasymGamma}}\ \isabound{a}\ \isabound{A}{\isachardot}{\kern0pt}\ \isavar{Mor}\ \isabound{{\isasymDelta}}\ \isabound{{\isasymsigma}}\ \isabound{{\isasymGamma}}\ {\isasymlongrightarrow}\ \isavar{El}\ \isabound{{\isasymDelta}}\ \isabound{a}\ {\isacharparenleft}{\kern0pt}\isaconst{gml{\isacharunderscore}{\kern0pt}subT}\ \isabound{{\isasymsigma}}\ \isabound{A}{\isacharparenright}{\kern0pt}\ {\isasymlongrightarrow}\ \isavar{Mor}\ \isabound{{\isasymDelta}}\ {\isacharparenleft}{\kern0pt}\isaconst{case{\isacharunderscore}{\kern0pt}nat}\ \isabound{a}\ \isabound{{\isasymsigma}}{\isacharparenright}{\kern0pt}\ {\isacharparenleft}{\kern0pt}\isabound{A}\ {\isacharhash}{\kern0pt}\ \isabound{{\isasymGamma}}{\isacharparenright}{\kern0pt}{\isacharparenright}{\kern0pt}\ {\isasymand}\ {\isacharparenleft}{\kern0pt}{\isasymforall}\isabound{{\isasymDelta}}\ \isabound{{\isasymsigma}}\ \isabound{{\isasymGamma}}\ \isabound{{\isasymTheta}}\ \isabound{{\isasymrho}}{\isachardot}{\kern0pt}\ \isavar{Mor}\ \isabound{{\isasymDelta}}\ \isabound{{\isasymsigma}}\ \isabound{{\isasymGamma}}\ {\isasymlongrightarrow}\ \isavar{Mor}\ \isabound{{\isasymTheta}}\ \isabound{{\isasymrho}}\ \isabound{{\isasymDelta}}\ {\isasymlongrightarrow}\ \isavar{Mor}\ \isabound{{\isasymTheta}}\ {\isacharparenleft}{\kern0pt}{\isasymlambda}\isabound{i}{\isachardot}{\kern0pt}\ \isaconst{gml{\isacharunderscore}{\kern0pt}subO}\ \isabound{{\isasymrho}}\ {\isacharparenleft}{\kern0pt}\isabound{{\isasymsigma}}\ \isabound{i}{\isacharparenright}{\kern0pt}{\isacharparenright}{\kern0pt}\ \isabound{{\isasymGamma}}{\isacharparenright}{\kern0pt}{\isacharparenright}{\kern0pt}\ {\isasymand}\ {\isacharparenleft}{\kern0pt}{\isacharparenleft}{\kern0pt}{\isacharparenleft}{\kern0pt}{\isasymforall}\isabound{{\isasymGamma}}\ \isabound{A}\ \isabound{{\isasymDelta}}\ \isabound{{\isasymsigma}}{\isachardot}{\kern0pt}\ \isavar{Ty}\ \isabound{{\isasymGamma}}\ \isabound{A}\ {\isasymlongrightarrow}\ \isavar{Mor}\ \isabound{{\isasymDelta}}\ \isabound{{\isasymsigma}}\ \isabound{{\isasymGamma}}\ {\isasymlongrightarrow}\ \isavar{Ty}\ \isabound{{\isasymDelta}}\ {\isacharparenleft}{\kern0pt}\isaconst{gml{\isacharunderscore}{\kern0pt}subT}\ \isabound{{\isasymsigma}}\ \isabound{A}{\isacharparenright}{\kern0pt}{\isacharparenright}{\kern0pt}\ {\isasymand}\ {\isacharparenleft}{\kern0pt}{\isasymforall}\isabound{{\isasymGamma}}\ \isabound{A}\ \isabound{B}\ \isabound{{\isasymDelta}}\ \isabound{{\isasymsigma}}{\isachardot}{\kern0pt}\ \isavar{TyEq}\ \isabound{{\isasymGamma}}\ \isabound{A}\ \isabound{B}\ {\isasymlongrightarrow}\ \isavar{Mor}\ \isabound{{\isasymDelta}}\ \isabound{{\isasymsigma}}\ \isabound{{\isasymGamma}}\ {\isasymlongrightarrow}\ \isavar{TyEq}\ \isabound{{\isasymDelta}}\ {\isacharparenleft}{\kern0pt}\isaconst{gml{\isacharunderscore}{\kern0pt}subT}\ \isabound{{\isasymsigma}}\ \isabound{A}{\isacharparenright}{\kern0pt}\ {\isacharparenleft}{\kern0pt}\isaconst{gml{\isacharunderscore}{\kern0pt}subT}\ \isabound{{\isasymsigma}}\ \isabound{B}{\isacharparenright}{\kern0pt}{\isacharparenright}{\kern0pt}\ {\isasymand}\ {\isacharparenleft}{\kern0pt}{\isasymforall}\isabound{{\isasymGamma}}\ \isabound{a}\ \isabound{A}\ \isabound{{\isasymDelta}}\ \isabound{{\isasymsigma}}{\isachardot}{\kern0pt}\ \isavar{El}\ \isabound{{\isasymGamma}}\ \isabound{a}\ \isabound{A}\ {\isasymlongrightarrow}\ \isavar{Mor}\ \isabound{{\isasymDelta}}\ \isabound{{\isasymsigma}}\ \isabound{{\isasymGamma}}\ {\isasymlongrightarrow}\ \isavar{El}\ \isabound{{\isasymDelta}}\ {\isacharparenleft}{\kern0pt}\isaconst{gml{\isacharunderscore}{\kern0pt}subO}\ \isabound{{\isasymsigma}}\ \isabound{a}{\isacharparenright}{\kern0pt}\ {\isacharparenleft}{\kern0pt}\isaconst{gml{\isacharunderscore}{\kern0pt}subT}\ \isabound{{\isasymsigma}}\ \isabound{A}{\isacharparenright}{\kern0pt}{\isacharparenright}{\kern0pt}{\isacharparenright}{\kern0pt}\ {\isasymand}\ {\isacharparenleft}{\kern0pt}{\isacharparenleft}{\kern0pt}{\isasymforall}\isabound{{\isasymGamma}}\ \isabound{a}\ \isabound{b}\ \isabound{A}\ \isabound{{\isasymDelta}}\ \isabound{{\isasymsigma}}{\isachardot}{\kern0pt}\ \isavar{ElEq}\ \isabound{{\isasymGamma}}\ \isabound{a}\ \isabound{b}\ \isabound{A}\ {\isasymlongrightarrow}\ \isavar{Mor}\ \isabound{{\isasymDelta}}\ \isabound{{\isasymsigma}}\ \isabound{{\isasymGamma}}\ {\isasymlongrightarrow}\ \isavar{ElEq}\ \isabound{{\isasymDelta}}\ {\isacharparenleft}{\kern0pt}\isaconst{gml{\isacharunderscore}{\kern0pt}subO}\ \isabound{{\isasymsigma}}\ \isabound{a}{\isacharparenright}{\kern0pt}\ {\isacharparenleft}{\kern0pt}\isaconst{gml{\isacharunderscore}{\kern0pt}subO}\ \isabound{{\isasymsigma}}\ \isabound{b}{\isacharparenright}{\kern0pt}\ {\isacharparenleft}{\kern0pt}\isaconst{gml{\isacharunderscore}{\kern0pt}subT}\ \isabound{{\isasymsigma}}\ \isabound{A}{\isacharparenright}{\kern0pt}{\isacharparenright}{\kern0pt}\ {\isasymand}\ {\isacharparenleft}{\kern0pt}{\isasymforall}\isabound{{\isasymGamma}}\ \isabound{a}\ \isabound{a{\isacharprime}{\kern0pt}}\ \isabound{A}\ \isabound{B}{\isachardot}{\kern0pt}\ \isavar{ElEq}\ \isabound{{\isasymGamma}}\ \isabound{a}\ \isabound{a{\isacharprime}{\kern0pt}}\ \isabound{A}\ {\isasymlongrightarrow}\ \isavar{Ty}\ {\isacharparenleft}{\kern0pt}\isabound{A}\ {\isacharhash}{\kern0pt}\ \isabound{{\isasymGamma}}{\isacharparenright}{\kern0pt}\ \isabound{B}\ {\isasymlongrightarrow}\ \isavar{TyEq}\ \isabound{{\isasymGamma}}\ {\isacharparenleft}{\kern0pt}\isaconst{gml{\isacharunderscore}{\kern0pt}instT}\ \isabound{a}\ \isabound{B}{\isacharparenright}{\kern0pt}\ {\isacharparenleft}{\kern0pt}\isaconst{gml{\isacharunderscore}{\kern0pt}instT}\ \isabound{a{\isacharprime}{\kern0pt}}\ \isabound{B}{\isacharparenright}{\kern0pt}{\isacharparenright}{\kern0pt}{\isacharparenright}{\kern0pt}\ {\isasymand}\ {\isacharparenleft}{\kern0pt}{\isasymforall}\isabound{{\isasymGamma}}\ \isabound{a}\ \isabound{a{\isacharprime}{\kern0pt}}\ \isabound{A}\ \isabound{b}\ \isabound{B}{\isachardot}{\kern0pt}\ \isavar{ElEq}\ \isabound{{\isasymGamma}}\ \isabound{a}\ \isabound{a{\isacharprime}{\kern0pt}}\ \isabound{A}\ {\isasymlongrightarrow}\ \isavar{El}\ {\isacharparenleft}{\kern0pt}\isabound{A}\ {\isacharhash}{\kern0pt}\ \isabound{{\isasymGamma}}{\isacharparenright}{\kern0pt}\ \isabound{b}\ \isabound{B}\ {\isasymlongrightarrow}\ \isavar{ElEq}\ \isabound{{\isasymGamma}}\ {\isacharparenleft}{\kern0pt}\isaconst{gml{\isacharunderscore}{\kern0pt}instO}\ \isabound{a}\ \isabound{b}{\isacharparenright}{\kern0pt}\ {\isacharparenleft}{\kern0pt}\isaconst{gml{\isacharunderscore}{\kern0pt}instO}\ \isabound{a{\isacharprime}{\kern0pt}}\ \isabound{b}{\isacharparenright}{\kern0pt}\ {\isacharparenleft}{\kern0pt}\isaconst{gml{\isacharunderscore}{\kern0pt}instT}\ \isabound{a}\ \isabound{B}{\isacharparenright}{\kern0pt}{\isacharparenright}{\kern0pt}\ {\isasymand}\ {\isacharparenleft}{\kern0pt}{\isasymforall}\isabound{{\isasymGamma}}\ \isabound{B}\ \isabound{k}\ \isabound{{\isasymDelta}}\ \isabound{{\isasymsigma}}\ \isabound{{\isasymsigma}{\isacharprime}{\kern0pt}}{\isachardot}{\kern0pt}\ \isavar{Ty}\ \isabound{{\isasymGamma}}\ \isabound{B}\ {\isasymlongrightarrow}\ \isabound{k}\ {\isasymle}\ \isaconst{length}\ \isabound{{\isasymGamma}}\ {\isasymlongrightarrow}\ \isavar{Mor}\ \isabound{{\isasymDelta}}\ {\isacharparenleft}{\kern0pt}{\isasymlambda}\isabound{i}{\isachardot}{\kern0pt}\ \isabound{{\isasymsigma}}\ {\isacharparenleft}{\kern0pt}\isabound{k}\ {\isacharplus}{\kern0pt}\ \isabound{i}{\isacharparenright}{\kern0pt}{\isacharparenright}{\kern0pt}\ {\isacharparenleft}{\kern0pt}\isaconst{drop}\ \isabound{k}\ \isabound{{\isasymGamma}}{\isacharparenright}{\kern0pt}\ {\isasymlongrightarrow}\ {\isacharparenleft}{\kern0pt}{\isasymforall}\isabound{i}{\isachardot}{\kern0pt}\ \isaconst{Suc}\ \isabound{i}\ {\isacharless}{\kern0pt}\ \isabound{k}\ {\isasymlongrightarrow}\ \isavar{Ty}\ {\isacharparenleft}{\kern0pt}\isaconst{drop}\ {\isacharparenleft}{\kern0pt}\isaconst{Suc}\ \isabound{i}{\isacharparenright}{\kern0pt}\ \isabound{{\isasymGamma}}{\isacharparenright}{\kern0pt}\ {\isacharparenleft}{\kern0pt}\isabound{{\isasymGamma}}\ {\isacharbang}{\kern0pt}\ \isabound{i}{\isacharparenright}{\kern0pt}{\isacharparenright}{\kern0pt}\ {\isasymlongrightarrow}\ {\isacharparenleft}{\kern0pt}{\isasymforall}\isabound{i}{\isacharless}{\kern0pt}\isabound{k}{\isachardot}{\kern0pt}\ \isavar{ElEq}\ \isabound{{\isasymDelta}}\ {\isacharparenleft}{\kern0pt}\isabound{{\isasymsigma}}\ \isabound{i}{\isacharparenright}{\kern0pt}\ {\isacharparenleft}{\kern0pt}\isabound{{\isasymsigma}{\isacharprime}{\kern0pt}}\ \isabound{i}{\isacharparenright}{\kern0pt}\ {\isacharparenleft}{\kern0pt}\isaconst{gml{\isacharunderscore}{\kern0pt}subT}\ {\isacharparenleft}{\kern0pt}{\isasymlambda}\isabound{j}{\isachardot}{\kern0pt}\ \isabound{{\isasymsigma}}\ {\isacharparenleft}{\kern0pt}\isaconst{Suc}\ {\isacharparenleft}{\kern0pt}\isabound{i}\ {\isacharplus}{\kern0pt}\ \isabound{j}{\isacharparenright}{\kern0pt}{\isacharparenright}{\kern0pt}{\isacharparenright}{\kern0pt}\ {\isacharparenleft}{\kern0pt}\isabound{{\isasymGamma}}\ {\isacharbang}{\kern0pt}\ \isabound{i}{\isacharparenright}{\kern0pt}{\isacharparenright}{\kern0pt}{\isacharparenright}{\kern0pt}\ {\isasymlongrightarrow}\ {\isacharparenleft}{\kern0pt}{\isasymforall}\isabound{i}{\isasymge}\isabound{k}{\isachardot}{\kern0pt}\ \isabound{{\isasymsigma}{\isacharprime}{\kern0pt}}\ \isabound{i}\ {\isacharequal}{\kern0pt}\ \isabound{{\isasymsigma}}\ \isabound{i}{\isacharparenright}{\kern0pt}\ {\isasymlongrightarrow}\ \isavar{TyEq}\ \isabound{{\isasymDelta}}\ {\isacharparenleft}{\kern0pt}\isaconst{gml{\isacharunderscore}{\kern0pt}subT}\ \isabound{{\isasymsigma}}\ \isabound{B}{\isacharparenright}{\kern0pt}\ {\isacharparenleft}{\kern0pt}\isaconst{gml{\isacharunderscore}{\kern0pt}subT}\ \isabound{{\isasymsigma}{\isacharprime}{\kern0pt}}\ \isabound{B}{\isacharparenright}{\kern0pt}{\isacharparenright}{\kern0pt}{\isacharparenright}{\kern0pt}\ {\isasymand}\ {\isacharparenleft}{\kern0pt}{\isacharparenleft}{\kern0pt}{\isasymforall}\isabound{{\isasymGamma}}\ \isabound{b}\ \isabound{B}\ \isabound{k}\ \isabound{{\isasymDelta}}\ \isabound{{\isasymsigma}}\ \isabound{{\isasymsigma}{\isacharprime}{\kern0pt}}{\isachardot}{\kern0pt}\ \isavar{El}\ \isabound{{\isasymGamma}}\ \isabound{b}\ \isabound{B}\ {\isasymlongrightarrow}\ \isabound{k}\ {\isasymle}\ \isaconst{length}\ \isabound{{\isasymGamma}}\ {\isasymlongrightarrow}\ \isavar{Mor}\ \isabound{{\isasymDelta}}\ {\isacharparenleft}{\kern0pt}{\isasymlambda}\isabound{i}{\isachardot}{\kern0pt}\ \isabound{{\isasymsigma}}\ {\isacharparenleft}{\kern0pt}\isabound{k}\ {\isacharplus}{\kern0pt}\ \isabound{i}{\isacharparenright}{\kern0pt}{\isacharparenright}{\kern0pt}\ {\isacharparenleft}{\kern0pt}\isaconst{drop}\ \isabound{k}\ \isabound{{\isasymGamma}}{\isacharparenright}{\kern0pt}\ {\isasymlongrightarrow}\ {\isacharparenleft}{\kern0pt}{\isasymforall}\isabound{i}{\isachardot}{\kern0pt}\ \isaconst{Suc}\ \isabound{i}\ {\isacharless}{\kern0pt}\ \isabound{k}\ {\isasymlongrightarrow}\ \isavar{Ty}\ {\isacharparenleft}{\kern0pt}\isaconst{drop}\ {\isacharparenleft}{\kern0pt}\isaconst{Suc}\ \isabound{i}{\isacharparenright}{\kern0pt}\ \isabound{{\isasymGamma}}{\isacharparenright}{\kern0pt}\ {\isacharparenleft}{\kern0pt}\isabound{{\isasymGamma}}\ {\isacharbang}{\kern0pt}\ \isabound{i}{\isacharparenright}{\kern0pt}{\isacharparenright}{\kern0pt}\ {\isasymlongrightarrow}\ {\isacharparenleft}{\kern0pt}{\isasymforall}\isabound{i}{\isacharless}{\kern0pt}\isabound{k}{\isachardot}{\kern0pt}\ \isavar{ElEq}\ \isabound{{\isasymDelta}}\ {\isacharparenleft}{\kern0pt}\isabound{{\isasymsigma}}\ \isabound{i}{\isacharparenright}{\kern0pt}\ {\isacharparenleft}{\kern0pt}\isabound{{\isasymsigma}{\isacharprime}{\kern0pt}}\ \isabound{i}{\isacharparenright}{\kern0pt}\ {\isacharparenleft}{\kern0pt}\isaconst{gml{\isacharunderscore}{\kern0pt}subT}\ {\isacharparenleft}{\kern0pt}{\isasymlambda}\isabound{j}{\isachardot}{\kern0pt}\ \isabound{{\isasymsigma}}\ {\isacharparenleft}{\kern0pt}\isaconst{Suc}\ {\isacharparenleft}{\kern0pt}\isabound{i}\ {\isacharplus}{\kern0pt}\ \isabound{j}{\isacharparenright}{\kern0pt}{\isacharparenright}{\kern0pt}{\isacharparenright}{\kern0pt}\ {\isacharparenleft}{\kern0pt}\isabound{{\isasymGamma}}\ {\isacharbang}{\kern0pt}\ \isabound{i}{\isacharparenright}{\kern0pt}{\isacharparenright}{\kern0pt}{\isacharparenright}{\kern0pt}\ {\isasymlongrightarrow}\ {\isacharparenleft}{\kern0pt}{\isasymforall}\isabound{i}{\isasymge}\isabound{k}{\isachardot}{\kern0pt}\ \isabound{{\isasymsigma}{\isacharprime}{\kern0pt}}\ \isabound{i}\ {\isacharequal}{\kern0pt}\ \isabound{{\isasymsigma}}\ \isabound{i}{\isacharparenright}{\kern0pt}\ {\isasymlongrightarrow}\ \isavar{ElEq}\ \isabound{{\isasymDelta}}\ {\isacharparenleft}{\kern0pt}\isaconst{gml{\isacharunderscore}{\kern0pt}subO}\ \isabound{{\isasymsigma}}\ \isabound{b}{\isacharparenright}{\kern0pt}\ {\isacharparenleft}{\kern0pt}\isaconst{gml{\isacharunderscore}{\kern0pt}subO}\ \isabound{{\isasymsigma}{\isacharprime}{\kern0pt}}\ \isabound{b}{\isacharparenright}{\kern0pt}\ {\isacharparenleft}{\kern0pt}\isaconst{gml{\isacharunderscore}{\kern0pt}subT}\ \isabound{{\isasymsigma}}\ \isabound{B}{\isacharparenright}{\kern0pt}{\isacharparenright}{\kern0pt}\ {\isasymand}\ {\isacharparenleft}{\kern0pt}{\isasymforall}\isabound{{\isasymGamma}}\ \isabound{A}\ \isabound{B}{\isachardot}{\kern0pt}\ \isavar{Ty}\ \isabound{{\isasymGamma}}\ \isabound{A}\ {\isasymlongrightarrow}\ \isavar{Ty}\ {\isacharparenleft}{\kern0pt}\isabound{A}\ {\isacharhash}{\kern0pt}\ \isabound{{\isasymGamma}}{\isacharparenright}{\kern0pt}\ \isabound{B}\ {\isasymlongrightarrow}\ \isavar{Ty}\ \isabound{{\isasymGamma}}\ {\isacharparenleft}{\kern0pt}\isaconst{gmlPi}\ \isabound{A}\ \isabound{B}{\isacharparenright}{\kern0pt}{\isacharparenright}{\kern0pt}\ {\isasymand}\ {\isacharparenleft}{\kern0pt}{\isasymforall}\isabound{{\isasymGamma}}\ \isabound{A}\ \isabound{A{\isacharprime}{\kern0pt}}\ \isabound{B}\ \isabound{B{\isacharprime}{\kern0pt}}{\isachardot}{\kern0pt}\ \isavar{TyEq}\ \isabound{{\isasymGamma}}\ \isabound{A}\ \isabound{A{\isacharprime}{\kern0pt}}\ {\isasymlongrightarrow}\ \isavar{TyEq}\ {\isacharparenleft}{\kern0pt}\isabound{A}\ {\isacharhash}{\kern0pt}\ \isabound{{\isasymGamma}}{\isacharparenright}{\kern0pt}\ \isabound{B}\ \isabound{B{\isacharprime}{\kern0pt}}\ {\isasymlongrightarrow}\ \isavar{TyEq}\ \isabound{{\isasymGamma}}\ {\isacharparenleft}{\kern0pt}\isaconst{gmlPi}\ \isabound{A}\ \isabound{B}{\isacharparenright}{\kern0pt}\ {\isacharparenleft}{\kern0pt}\isaconst{gmlPi}\ \isabound{A{\isacharprime}{\kern0pt}}\ \isabound{B{\isacharprime}{\kern0pt}}{\isacharparenright}{\kern0pt}{\isacharparenright}{\kern0pt}{\isacharparenright}{\kern0pt}\ {\isasymand}\ {\isacharparenleft}{\kern0pt}{\isacharparenleft}{\kern0pt}{\isasymforall}\isabound{{\isasymGamma}}\ \isabound{A}\ \isabound{b}\ \isabound{B}{\isachardot}{\kern0pt}\ \isavar{Ty}\ \isabound{{\isasymGamma}}\ \isabound{A}\ {\isasymlongrightarrow}\ \isavar{El}\ {\isacharparenleft}{\kern0pt}\isabound{A}\ {\isacharhash}{\kern0pt}\ \isabound{{\isasymGamma}}{\isacharparenright}{\kern0pt}\ \isabound{b}\ \isabound{B}\ {\isasymlongrightarrow}\ \isavar{El}\ \isabound{{\isasymGamma}}\ {\isacharparenleft}{\kern0pt}\isaconst{gmlLam}\ \isabound{A}\ \isabound{b}{\isacharparenright}{\kern0pt}\ {\isacharparenleft}{\kern0pt}\isaconst{gmlPi}\ \isabound{A}\ \isabound{B}{\isacharparenright}{\kern0pt}{\isacharparenright}{\kern0pt}\ {\isasymand}\ {\isacharparenleft}{\kern0pt}{\isasymforall}\isabound{{\isasymGamma}}\ \isabound{A}\ \isabound{b}\ \isabound{b{\isacharprime}{\kern0pt}}\ \isabound{B}{\isachardot}{\kern0pt}\ \isavar{Ty}\ \isabound{{\isasymGamma}}\ \isabound{A}\ {\isasymlongrightarrow}\ \isavar{ElEq}\ {\isacharparenleft}{\kern0pt}\isabound{A}\ {\isacharhash}{\kern0pt}\ \isabound{{\isasymGamma}}{\isacharparenright}{\kern0pt}\ \isabound{b}\ \isabound{b{\isacharprime}{\kern0pt}}\ \isabound{B}\ {\isasymlongrightarrow}\ \isavar{ElEq}\ \isabound{{\isasymGamma}}\ {\isacharparenleft}{\kern0pt}\isaconst{gmlLam}\ \isabound{A}\ \isabound{b}{\isacharparenright}{\kern0pt}\ {\isacharparenleft}{\kern0pt}\isaconst{gmlLam}\ \isabound{A}\ \isabound{b{\isacharprime}{\kern0pt}}{\isacharparenright}{\kern0pt}\ {\isacharparenleft}{\kern0pt}\isaconst{gmlPi}\ \isabound{A}\ \isabound{B}{\isacharparenright}{\kern0pt}{\isacharparenright}{\kern0pt}{\isacharparenright}{\kern0pt}\ {\isasymand}\ {\isacharparenleft}{\kern0pt}{\isasymforall}\isabound{A}\ \isabound{{\isasymGamma}}\ \isabound{B}\ \isabound{f}\ \isabound{a}{\isachardot}{\kern0pt}\ \isavar{Ty}\ {\isacharparenleft}{\kern0pt}\isabound{A}\ {\isacharhash}{\kern0pt}\ \isabound{{\isasymGamma}}{\isacharparenright}{\kern0pt}\ \isabound{B}\ {\isasymlongrightarrow}\ \isavar{El}\ \isabound{{\isasymGamma}}\ \isabound{f}\ {\isacharparenleft}{\kern0pt}\isaconst{gmlPi}\ \isabound{A}\ \isabound{B}{\isacharparenright}{\kern0pt}\ {\isasymlongrightarrow}\ \isavar{El}\ \isabound{{\isasymGamma}}\ \isabound{a}\ \isabound{A}\ {\isasymlongrightarrow}\ \isavar{El}\ \isabound{{\isasymGamma}}\ {\isacharparenleft}{\kern0pt}\isaconst{gmlApp}\ \isabound{f}\ \isabound{a}{\isacharparenright}{\kern0pt}\ {\isacharparenleft}{\kern0pt}\isaconst{gml{\isacharunderscore}{\kern0pt}instT}\ \isabound{a}\ \isabound{B}{\isacharparenright}{\kern0pt}{\isacharparenright}{\kern0pt}\ {\isasymand}\ {\isacharparenleft}{\kern0pt}{\isasymforall}\isabound{A}\ \isabound{{\isasymGamma}}\ \isabound{B}\ \isabound{f}\ \isabound{f{\isacharprime}{\kern0pt}}\ \isabound{a}\ \isabound{a{\isacharprime}{\kern0pt}}{\isachardot}{\kern0pt}\ \isavar{Ty}\ {\isacharparenleft}{\kern0pt}\isabound{A}\ {\isacharhash}{\kern0pt}\ \isabound{{\isasymGamma}}{\isacharparenright}{\kern0pt}\ \isabound{B}\ {\isasymlongrightarrow}\ \isavar{ElEq}\ \isabound{{\isasymGamma}}\ \isabound{f}\ \isabound{f{\isacharprime}{\kern0pt}}\ {\isacharparenleft}{\kern0pt}\isaconst{gmlPi}\ \isabound{A}\ \isabound{B}{\isacharparenright}{\kern0pt}\ {\isasymlongrightarrow}\ \isavar{ElEq}\ \isabound{{\isasymGamma}}\ \isabound{a}\ \isabound{a{\isacharprime}{\kern0pt}}\ \isabound{A}\ {\isasymlongrightarrow}\ \isavar{ElEq}\ \isabound{{\isasymGamma}}\ {\isacharparenleft}{\kern0pt}\isaconst{gmlApp}\ \isabound{f}\ \isabound{a}{\isacharparenright}{\kern0pt}\ {\isacharparenleft}{\kern0pt}\isaconst{gmlApp}\ \isabound{f{\isacharprime}{\kern0pt}}\ \isabound{a{\isacharprime}{\kern0pt}}{\isacharparenright}{\kern0pt}\ {\isacharparenleft}{\kern0pt}\isaconst{gml{\isacharunderscore}{\kern0pt}instT}\ \isabound{a}\ \isabound{B}{\isacharparenright}{\kern0pt}{\isacharparenright}{\kern0pt}{\isacharparenright}{\kern0pt}\ {\isasymand}\ {\isacharparenleft}{\kern0pt}{\isacharparenleft}{\kern0pt}{\isacharparenleft}{\kern0pt}{\isacharparenleft}{\kern0pt}{\isasymforall}\isabound{A}\ \isabound{{\isasymGamma}}\ \isabound{B}\ \isabound{b}\ \isabound{a}{\isachardot}{\kern0pt}\ \isavar{Ty}\ {\isacharparenleft}{\kern0pt}\isabound{A}\ {\isacharhash}{\kern0pt}\ \isabound{{\isasymGamma}}{\isacharparenright}{\kern0pt}\ \isabound{B}\ {\isasymlongrightarrow}\ \isavar{El}\ {\isacharparenleft}{\kern0pt}\isabound{A}\ {\isacharhash}{\kern0pt}\ \isabound{{\isasymGamma}}{\isacharparenright}{\kern0pt}\ \isabound{b}\ \isabound{B}\ {\isasymlongrightarrow}\ \isavar{El}\ \isabound{{\isasymGamma}}\ \isabound{a}\ \isabound{A}\ {\isasymlongrightarrow}\ \isavar{ElEq}\ \isabound{{\isasymGamma}}\ {\isacharparenleft}{\kern0pt}\isaconst{gmlApp}\ {\isacharparenleft}{\kern0pt}\isaconst{gmlLam}\ \isabound{A}\ \isabound{b}{\isacharparenright}{\kern0pt}\ \isabound{a}{\isacharparenright}{\kern0pt}\ {\isacharparenleft}{\kern0pt}\isaconst{gml{\isacharunderscore}{\kern0pt}instO}\ \isabound{a}\ \isabound{b}{\isacharparenright}{\kern0pt}\ {\isacharparenleft}{\kern0pt}\isaconst{gml{\isacharunderscore}{\kern0pt}instT}\ \isabound{a}\ \isabound{B}{\isacharparenright}{\kern0pt}{\isacharparenright}{\kern0pt}\ {\isasymand}\ {\isacharparenleft}{\kern0pt}{\isasymforall}\isabound{{\isasymGamma}}\ \isabound{A}\ \isabound{B}\ \isabound{f}{\isachardot}{\kern0pt}\ \isavar{Ty}\ \isabound{{\isasymGamma}}\ \isabound{A}\ {\isasymlongrightarrow}\ \isavar{Ty}\ {\isacharparenleft}{\kern0pt}\isabound{A}\ {\isacharhash}{\kern0pt}\ \isabound{{\isasymGamma}}{\isacharparenright}{\kern0pt}\ \isabound{B}\ {\isasymlongrightarrow}\ \isavar{El}\ \isabound{{\isasymGamma}}\ \isabound{f}\ {\isacharparenleft}{\kern0pt}\isaconst{gmlPi}\ \isabound{A}\ \isabound{B}{\isacharparenright}{\kern0pt}\ {\isasymlongrightarrow}\ \isavar{ElEq}\ \isabound{{\isasymGamma}}\ {\isacharparenleft}{\kern0pt}\isaconst{gmlLam}\ \isabound{A}\ {\isacharparenleft}{\kern0pt}\isaconst{gmlApp}\ {\isacharparenleft}{\kern0pt}\isaconst{gml{\isacharunderscore}{\kern0pt}liftO}\ \isabound{f}{\isacharparenright}{\kern0pt}\ {\isacharparenleft}{\kern0pt}\isaconst{gmlV}\ {\isadigit{0}}{\isacharparenright}{\kern0pt}{\isacharparenright}{\kern0pt}{\isacharparenright}{\kern0pt}\ \isabound{f}\ {\isacharparenleft}{\kern0pt}\isaconst{gmlPi}\ \isabound{A}\ \isabound{B}{\isacharparenright}{\kern0pt}{\isacharparenright}{\kern0pt}\ {\isasymand}\ {\isacharparenleft}{\kern0pt}{\isasymforall}\isabound{{\isasymGamma}}\ \isabound{A}\ \isabound{B}{\isachardot}{\kern0pt}\ \isavar{Ty}\ \isabound{{\isasymGamma}}\ \isabound{A}\ {\isasymlongrightarrow}\ \isavar{Ty}\ {\isacharparenleft}{\kern0pt}\isabound{A}\ {\isacharhash}{\kern0pt}\ \isabound{{\isasymGamma}}{\isacharparenright}{\kern0pt}\ \isabound{B}\ {\isasymlongrightarrow}\ \isavar{Ty}\ \isabound{{\isasymGamma}}\ {\isacharparenleft}{\kern0pt}\isaconst{gmlSig}\ \isabound{A}\ \isabound{B}{\isacharparenright}{\kern0pt}{\isacharparenright}{\kern0pt}{\isacharparenright}{\kern0pt}\ {\isasymand}\ {\isacharparenleft}{\kern0pt}{\isacharparenleft}{\kern0pt}{\isasymforall}\isabound{{\isasymGamma}}\ \isabound{A}\ \isabound{A{\isacharprime}{\kern0pt}}\ \isabound{B}\ \isabound{B{\isacharprime}{\kern0pt}}{\isachardot}{\kern0pt}\ \isavar{TyEq}\ \isabound{{\isasymGamma}}\ \isabound{A}\ \isabound{A{\isacharprime}{\kern0pt}}\ {\isasymlongrightarrow}\ \isavar{TyEq}\ {\isacharparenleft}{\kern0pt}\isabound{A}\ {\isacharhash}{\kern0pt}\ \isabound{{\isasymGamma}}{\isacharparenright}{\kern0pt}\ \isabound{B}\ \isabound{B{\isacharprime}{\kern0pt}}\ {\isasymlongrightarrow}\ \isavar{TyEq}\ \isabound{{\isasymGamma}}\ {\isacharparenleft}{\kern0pt}\isaconst{gmlSig}\ \isabound{A}\ \isabound{B}{\isacharparenright}{\kern0pt}\ {\isacharparenleft}{\kern0pt}\isaconst{gmlSig}\ \isabound{A{\isacharprime}{\kern0pt}}\ \isabound{B{\isacharprime}{\kern0pt}}{\isacharparenright}{\kern0pt}{\isacharparenright}{\kern0pt}\ {\isasymand}\ {\isacharparenleft}{\kern0pt}{\isasymforall}\isabound{A}\ \isabound{{\isasymGamma}}\ \isabound{B}\ \isabound{a}\ \isabound{b}{\isachardot}{\kern0pt}\ \isavar{Ty}\ {\isacharparenleft}{\kern0pt}\isabound{A}\ {\isacharhash}{\kern0pt}\ \isabound{{\isasymGamma}}{\isacharparenright}{\kern0pt}\ \isabound{B}\ {\isasymlongrightarrow}\ \isavar{El}\ \isabound{{\isasymGamma}}\ \isabound{a}\ \isabound{A}\ {\isasymlongrightarrow}\ \isavar{El}\ \isabound{{\isasymGamma}}\ \isabound{b}\ {\isacharparenleft}{\kern0pt}\isaconst{gml{\isacharunderscore}{\kern0pt}instT}\ \isabound{a}\ \isabound{B}{\isacharparenright}{\kern0pt}\ {\isasymlongrightarrow}\ \isavar{El}\ \isabound{{\isasymGamma}}\ {\isacharparenleft}{\kern0pt}\isaconst{gmlPair}\ \isabound{a}\ \isabound{b}{\isacharparenright}{\kern0pt}\ {\isacharparenleft}{\kern0pt}\isaconst{gmlSig}\ \isabound{A}\ \isabound{B}{\isacharparenright}{\kern0pt}{\isacharparenright}{\kern0pt}{\isacharparenright}{\kern0pt}\ {\isasymand}\ {\isacharparenleft}{\kern0pt}{\isasymforall}\isabound{A}\ \isabound{{\isasymGamma}}\ \isabound{B}\ \isabound{a}\ \isabound{a{\isacharprime}{\kern0pt}}\ \isabound{b}\ \isabound{b{\isacharprime}{\kern0pt}}{\isachardot}{\kern0pt}\ \isavar{Ty}\ {\isacharparenleft}{\kern0pt}\isabound{A}\ {\isacharhash}{\kern0pt}\ \isabound{{\isasymGamma}}{\isacharparenright}{\kern0pt}\ \isabound{B}\ {\isasymlongrightarrow}\ \isavar{ElEq}\ \isabound{{\isasymGamma}}\ \isabound{a}\ \isabound{a{\isacharprime}{\kern0pt}}\ \isabound{A}\ {\isasymlongrightarrow}\ \isavar{ElEq}\ \isabound{{\isasymGamma}}\ \isabound{b}\ \isabound{b{\isacharprime}{\kern0pt}}\ {\isacharparenleft}{\kern0pt}\isaconst{gml{\isacharunderscore}{\kern0pt}instT}\ \isabound{a}\ \isabound{B}{\isacharparenright}{\kern0pt}\ {\isasymlongrightarrow}\ \isavar{ElEq}\ \isabound{{\isasymGamma}}\ {\isacharparenleft}{\kern0pt}\isaconst{gmlPair}\ \isabound{a}\ \isabound{b}{\isacharparenright}{\kern0pt}\ {\isacharparenleft}{\kern0pt}\isaconst{gmlPair}\ \isabound{a{\isacharprime}{\kern0pt}}\ \isabound{b{\isacharprime}{\kern0pt}}{\isacharparenright}{\kern0pt}\ {\isacharparenleft}{\kern0pt}\isaconst{gmlSig}\ \isabound{A}\ \isabound{B}{\isacharparenright}{\kern0pt}{\isacharparenright}{\kern0pt}\ {\isasymand}\ {\isacharparenleft}{\kern0pt}{\isasymforall}\isabound{{\isasymGamma}}\ \isabound{A}\ \isabound{B}\ \isabound{C}\ \isabound{d}\ \isabound{c}{\isachardot}{\kern0pt}\ \isavar{Ty}\ \isabound{{\isasymGamma}}\ \isabound{A}\ {\isasymlongrightarrow}\ \isavar{Ty}\ {\isacharparenleft}{\kern0pt}\isabound{A}\ {\isacharhash}{\kern0pt}\ \isabound{{\isasymGamma}}{\isacharparenright}{\kern0pt}\ \isabound{B}\ {\isasymlongrightarrow}\ \isavar{Ty}\ {\isacharparenleft}{\kern0pt}\isaconst{gmlSig}\ \isabound{A}\ \isabound{B}\ {\isacharhash}{\kern0pt}\ \isabound{{\isasymGamma}}{\isacharparenright}{\kern0pt}\ \isabound{C}\ {\isasymlongrightarrow}\ \isavar{El}\ {\isacharparenleft}{\kern0pt}\isabound{B}\ {\isacharhash}{\kern0pt}\ \isabound{A}\ {\isacharhash}{\kern0pt}\ \isabound{{\isasymGamma}}{\isacharparenright}{\kern0pt}\ \isabound{d}\ {\isacharparenleft}{\kern0pt}\isaconst{gml{\isacharunderscore}{\kern0pt}mPair}\ \isabound{C}{\isacharparenright}{\kern0pt}\ {\isasymlongrightarrow}\ \isavar{El}\ \isabound{{\isasymGamma}}\ \isabound{c}\ {\isacharparenleft}{\kern0pt}\isaconst{gmlSig}\ \isabound{A}\ \isabound{B}{\isacharparenright}{\kern0pt}\ {\isasymlongrightarrow}\ \isavar{El}\ \isabound{{\isasymGamma}}\ {\isacharparenleft}{\kern0pt}\isaconst{gmlSpl}\ \isabound{C}\ \isabound{d}\ \isabound{c}{\isacharparenright}{\kern0pt}\ {\isacharparenleft}{\kern0pt}\isaconst{gml{\isacharunderscore}{\kern0pt}instT}\ \isabound{c}\ \isabound{C}{\isacharparenright}{\kern0pt}{\isacharparenright}{\kern0pt}{\isacharparenright}{\kern0pt}\ {\isasymand}\ {\isacharparenleft}{\kern0pt}{\isacharparenleft}{\kern0pt}{\isasymforall}\isabound{{\isasymGamma}}\ \isabound{A}\ \isabound{B}\ \isabound{C}\ \isabound{C{\isacharprime}{\kern0pt}}\ \isabound{d}\ \isabound{d{\isacharprime}{\kern0pt}}\ \isabound{c}\ \isabound{c{\isacharprime}{\kern0pt}}{\isachardot}{\kern0pt}\ \isavar{Ty}\ \isabound{{\isasymGamma}}\ \isabound{A}\ {\isasymlongrightarrow}\ \isavar{Ty}\ {\isacharparenleft}{\kern0pt}\isabound{A}\ {\isacharhash}{\kern0pt}\ \isabound{{\isasymGamma}}{\isacharparenright}{\kern0pt}\ \isabound{B}\ {\isasymlongrightarrow}\ \isavar{Ty}\ {\isacharparenleft}{\kern0pt}\isaconst{gmlSig}\ \isabound{A}\ \isabound{B}\ {\isacharhash}{\kern0pt}\ \isabound{{\isasymGamma}}{\isacharparenright}{\kern0pt}\ \isabound{C}\ {\isasymlongrightarrow}\ \isavar{TyEq}\ {\isacharparenleft}{\kern0pt}\isaconst{gmlSig}\ \isabound{A}\ \isabound{B}\ {\isacharhash}{\kern0pt}\ \isabound{{\isasymGamma}}{\isacharparenright}{\kern0pt}\ \isabound{C}\ \isabound{C{\isacharprime}{\kern0pt}}\ {\isasymlongrightarrow}\ \isavar{ElEq}\ {\isacharparenleft}{\kern0pt}\isabound{B}\ {\isacharhash}{\kern0pt}\ \isabound{A}\ {\isacharhash}{\kern0pt}\ \isabound{{\isasymGamma}}{\isacharparenright}{\kern0pt}\ \isabound{d}\ \isabound{d{\isacharprime}{\kern0pt}}\ {\isacharparenleft}{\kern0pt}\isaconst{gml{\isacharunderscore}{\kern0pt}mPair}\ \isabound{C}{\isacharparenright}{\kern0pt}\ {\isasymlongrightarrow}\ \isavar{ElEq}\ \isabound{{\isasymGamma}}\ \isabound{c}\ \isabound{c{\isacharprime}{\kern0pt}}\ {\isacharparenleft}{\kern0pt}\isaconst{gmlSig}\ \isabound{A}\ \isabound{B}{\isacharparenright}{\kern0pt}\ {\isasymlongrightarrow}\ \isavar{ElEq}\ \isabound{{\isasymGamma}}\ {\isacharparenleft}{\kern0pt}\isaconst{gmlSpl}\ \isabound{C}\ \isabound{d}\ \isabound{c}{\isacharparenright}{\kern0pt}\ {\isacharparenleft}{\kern0pt}\isaconst{gmlSpl}\ \isabound{C{\isacharprime}{\kern0pt}}\ \isabound{d{\isacharprime}{\kern0pt}}\ \isabound{c{\isacharprime}{\kern0pt}}{\isacharparenright}{\kern0pt}\ {\isacharparenleft}{\kern0pt}\isaconst{gml{\isacharunderscore}{\kern0pt}instT}\ \isabound{c}\ \isabound{C}{\isacharparenright}{\kern0pt}{\isacharparenright}{\kern0pt}\ {\isasymand}\ {\isacharparenleft}{\kern0pt}{\isasymforall}\isabound{{\isasymGamma}}\ \isabound{A}\ \isabound{B}\ \isabound{C}\ \isabound{d}\ \isabound{a}\ \isabound{b}{\isachardot}{\kern0pt}\ \isavar{Ty}\ \isabound{{\isasymGamma}}\ \isabound{A}\ {\isasymlongrightarrow}\ \isavar{Ty}\ {\isacharparenleft}{\kern0pt}\isabound{A}\ {\isacharhash}{\kern0pt}\ \isabound{{\isasymGamma}}{\isacharparenright}{\kern0pt}\ \isabound{B}\ {\isasymlongrightarrow}\ \isavar{Ty}\ {\isacharparenleft}{\kern0pt}\isaconst{gmlSig}\ \isabound{A}\ \isabound{B}\ {\isacharhash}{\kern0pt}\ \isabound{{\isasymGamma}}{\isacharparenright}{\kern0pt}\ \isabound{C}\ {\isasymlongrightarrow}\ \isavar{El}\ {\isacharparenleft}{\kern0pt}\isabound{B}\ {\isacharhash}{\kern0pt}\ \isabound{A}\ {\isacharhash}{\kern0pt}\ \isabound{{\isasymGamma}}{\isacharparenright}{\kern0pt}\ \isabound{d}\ {\isacharparenleft}{\kern0pt}\isaconst{gml{\isacharunderscore}{\kern0pt}mPair}\ \isabound{C}{\isacharparenright}{\kern0pt}\ {\isasymlongrightarrow}\ \isavar{El}\ \isabound{{\isasymGamma}}\ \isabound{a}\ \isabound{A}\ {\isasymlongrightarrow}\ \isavar{El}\ \isabound{{\isasymGamma}}\ \isabound{b}\ {\isacharparenleft}{\kern0pt}\isaconst{gml{\isacharunderscore}{\kern0pt}instT}\ \isabound{a}\ \isabound{B}{\isacharparenright}{\kern0pt}\ {\isasymlongrightarrow}\ \isavar{ElEq}\ \isabound{{\isasymGamma}}\ {\isacharparenleft}{\kern0pt}\isaconst{gmlSpl}\ \isabound{C}\ \isabound{d}\ {\isacharparenleft}{\kern0pt}\isaconst{gmlPair}\ \isabound{a}\ \isabound{b}{\isacharparenright}{\kern0pt}{\isacharparenright}{\kern0pt}\ {\isacharparenleft}{\kern0pt}\isaconst{gml{\isacharunderscore}{\kern0pt}inst{\isadigit{2}}O}\ \isabound{a}\ \isabound{b}\ \isabound{d}{\isacharparenright}{\kern0pt}\ {\isacharparenleft}{\kern0pt}\isaconst{gml{\isacharunderscore}{\kern0pt}instT}\ {\isacharparenleft}{\kern0pt}\isaconst{gmlPair}\ \isabound{a}\ \isabound{b}{\isacharparenright}{\kern0pt}\ \isabound{C}{\isacharparenright}{\kern0pt}{\isacharparenright}{\kern0pt}\ {\isasymand}\ {\isacharparenleft}{\kern0pt}{\isasymforall}\isabound{{\isasymGamma}}\ \isabound{A}\ \isabound{B}{\isachardot}{\kern0pt}\ \isavar{Ty}\ \isabound{{\isasymGamma}}\ \isabound{A}\ {\isasymlongrightarrow}\ \isavar{Ty}\ \isabound{{\isasymGamma}}\ \isabound{B}\ {\isasymlongrightarrow}\ \isavar{Ty}\ \isabound{{\isasymGamma}}\ {\isacharparenleft}{\kern0pt}\isaconst{gmlPlus}\ \isabound{A}\ \isabound{B}{\isacharparenright}{\kern0pt}{\isacharparenright}{\kern0pt}{\isacharparenright}{\kern0pt}\ {\isasymand}\ {\isacharparenleft}{\kern0pt}{\isacharparenleft}{\kern0pt}{\isasymforall}\isabound{{\isasymGamma}}\ \isabound{A}\ \isabound{A{\isacharprime}{\kern0pt}}\ \isabound{B}\ \isabound{B{\isacharprime}{\kern0pt}}{\isachardot}{\kern0pt}\ \isavar{TyEq}\ \isabound{{\isasymGamma}}\ \isabound{A}\ \isabound{A{\isacharprime}{\kern0pt}}\ {\isasymlongrightarrow}\ \isavar{TyEq}\ \isabound{{\isasymGamma}}\ \isabound{B}\ \isabound{B{\isacharprime}{\kern0pt}}\ {\isasymlongrightarrow}\ \isavar{TyEq}\ \isabound{{\isasymGamma}}\ {\isacharparenleft}{\kern0pt}\isaconst{gmlPlus}\ \isabound{A}\ \isabound{B}{\isacharparenright}{\kern0pt}\ {\isacharparenleft}{\kern0pt}\isaconst{gmlPlus}\ \isabound{A{\isacharprime}{\kern0pt}}\ \isabound{B{\isacharprime}{\kern0pt}}{\isacharparenright}{\kern0pt}{\isacharparenright}{\kern0pt}\ {\isasymand}\ {\isacharparenleft}{\kern0pt}{\isasymforall}\isabound{{\isasymGamma}}\ \isabound{B}\ \isabound{a}\ \isabound{A}{\isachardot}{\kern0pt}\ \isavar{Ty}\ \isabound{{\isasymGamma}}\ \isabound{B}\ {\isasymlongrightarrow}\ \isavar{El}\ \isabound{{\isasymGamma}}\ \isabound{a}\ \isabound{A}\ {\isasymlongrightarrow}\ \isavar{El}\ \isabound{{\isasymGamma}}\ {\isacharparenleft}{\kern0pt}\isaconst{gmlInl}\ \isabound{a}{\isacharparenright}{\kern0pt}\ {\isacharparenleft}{\kern0pt}\isaconst{gmlPlus}\ \isabound{A}\ \isabound{B}{\isacharparenright}{\kern0pt}{\isacharparenright}{\kern0pt}{\isacharparenright}{\kern0pt}\ {\isasymand}\ {\isacharparenleft}{\kern0pt}{\isasymforall}\isabound{{\isasymGamma}}\ \isabound{A}\ \isabound{b}\ \isabound{B}{\isachardot}{\kern0pt}\ \isavar{Ty}\ \isabound{{\isasymGamma}}\ \isabound{A}\ {\isasymlongrightarrow}\ \isavar{El}\ \isabound{{\isasymGamma}}\ \isabound{b}\ \isabound{B}\ {\isasymlongrightarrow}\ \isavar{El}\ \isabound{{\isasymGamma}}\ {\isacharparenleft}{\kern0pt}\isaconst{gmlInr}\ \isabound{b}{\isacharparenright}{\kern0pt}\ {\isacharparenleft}{\kern0pt}\isaconst{gmlPlus}\ \isabound{A}\ \isabound{B}{\isacharparenright}{\kern0pt}{\isacharparenright}{\kern0pt}\ {\isasymand}\ {\isacharparenleft}{\kern0pt}{\isasymforall}\isabound{{\isasymGamma}}\ \isabound{B}\ \isabound{a}\ \isabound{a{\isacharprime}{\kern0pt}}\ \isabound{A}{\isachardot}{\kern0pt}\ \isavar{Ty}\ \isabound{{\isasymGamma}}\ \isabound{B}\ {\isasymlongrightarrow}\ \isavar{ElEq}\ \isabound{{\isasymGamma}}\ \isabound{a}\ \isabound{a{\isacharprime}{\kern0pt}}\ \isabound{A}\ {\isasymlongrightarrow}\ \isavar{ElEq}\ \isabound{{\isasymGamma}}\ {\isacharparenleft}{\kern0pt}\isaconst{gmlInl}\ \isabound{a}{\isacharparenright}{\kern0pt}\ {\isacharparenleft}{\kern0pt}\isaconst{gmlInl}\ \isabound{a{\isacharprime}{\kern0pt}}{\isacharparenright}{\kern0pt}\ {\isacharparenleft}{\kern0pt}\isaconst{gmlPlus}\ \isabound{A}\ \isabound{B}{\isacharparenright}{\kern0pt}{\isacharparenright}{\kern0pt}{\isacharparenright}{\kern0pt}\ {\isasymand}\ {\isacharparenleft}{\kern0pt}{\isacharparenleft}{\kern0pt}{\isacharparenleft}{\kern0pt}{\isasymforall}\isabound{{\isasymGamma}}\ \isabound{A}\ \isabound{b}\ \isabound{b{\isacharprime}{\kern0pt}}\ \isabound{B}{\isachardot}{\kern0pt}\ \isavar{Ty}\ \isabound{{\isasymGamma}}\ \isabound{A}\ {\isasymlongrightarrow}\ \isavar{ElEq}\ \isabound{{\isasymGamma}}\ \isabound{b}\ \isabound{b{\isacharprime}{\kern0pt}}\ \isabound{B}\ {\isasymlongrightarrow}\ \isavar{ElEq}\ \isabound{{\isasymGamma}}\ {\isacharparenleft}{\kern0pt}\isaconst{gmlInr}\ \isabound{b}{\isacharparenright}{\kern0pt}\ {\isacharparenleft}{\kern0pt}\isaconst{gmlInr}\ \isabound{b{\isacharprime}{\kern0pt}}{\isacharparenright}{\kern0pt}\ {\isacharparenleft}{\kern0pt}\isaconst{gmlPlus}\ \isabound{A}\ \isabound{B}{\isacharparenright}{\kern0pt}{\isacharparenright}{\kern0pt}\ {\isasymand}\ {\isacharparenleft}{\kern0pt}{\isasymforall}\isabound{{\isasymGamma}}\ \isabound{A}\ \isabound{B}\ \isabound{C}\ \isabound{d}\ \isabound{e}\ \isabound{c}{\isachardot}{\kern0pt}\ \isavar{Ty}\ \isabound{{\isasymGamma}}\ \isabound{A}\ {\isasymlongrightarrow}\ \isavar{Ty}\ \isabound{{\isasymGamma}}\ \isabound{B}\ {\isasymlongrightarrow}\ \isavar{Ty}\ {\isacharparenleft}{\kern0pt}\isaconst{gmlPlus}\ \isabound{A}\ \isabound{B}\ {\isacharhash}{\kern0pt}\ \isabound{{\isasymGamma}}{\isacharparenright}{\kern0pt}\ \isabound{C}\ {\isasymlongrightarrow}\ \isavar{El}\ {\isacharparenleft}{\kern0pt}\isabound{A}\ {\isacharhash}{\kern0pt}\ \isabound{{\isasymGamma}}{\isacharparenright}{\kern0pt}\ \isabound{d}\ {\isacharparenleft}{\kern0pt}\isaconst{gml{\isacharunderscore}{\kern0pt}mInl}\ \isabound{C}{\isacharparenright}{\kern0pt}\ {\isasymlongrightarrow}\ \isavar{El}\ {\isacharparenleft}{\kern0pt}\isabound{B}\ {\isacharhash}{\kern0pt}\ \isabound{{\isasymGamma}}{\isacharparenright}{\kern0pt}\ \isabound{e}\ {\isacharparenleft}{\kern0pt}\isaconst{gml{\isacharunderscore}{\kern0pt}mInr}\ \isabound{C}{\isacharparenright}{\kern0pt}\ {\isasymlongrightarrow}\ \isavar{El}\ \isabound{{\isasymGamma}}\ \isabound{c}\ {\isacharparenleft}{\kern0pt}\isaconst{gmlPlus}\ \isabound{A}\ \isabound{B}{\isacharparenright}{\kern0pt}\ {\isasymlongrightarrow}\ \isavar{El}\ \isabound{{\isasymGamma}}\ {\isacharparenleft}{\kern0pt}\isaconst{gmlCase}\ \isabound{C}\ \isabound{d}\ \isabound{e}\ \isabound{c}{\isacharparenright}{\kern0pt}\ {\isacharparenleft}{\kern0pt}\isaconst{gml{\isacharunderscore}{\kern0pt}instT}\ \isabound{c}\ \isabound{C}{\isacharparenright}{\kern0pt}{\isacharparenright}{\kern0pt}\ {\isasymand}\ {\isacharparenleft}{\kern0pt}{\isasymforall}\isabound{{\isasymGamma}}\ \isabound{A}\ \isabound{B}\ \isabound{C}\ \isabound{C{\isacharprime}{\kern0pt}}\ \isabound{d}\ \isabound{d{\isacharprime}{\kern0pt}}\ \isabound{e}\ \isabound{e{\isacharprime}{\kern0pt}}\ \isabound{c}\ \isabound{c{\isacharprime}{\kern0pt}}{\isachardot}{\kern0pt}\ \isavar{Ty}\ \isabound{{\isasymGamma}}\ \isabound{A}\ {\isasymlongrightarrow}\ \isavar{Ty}\ \isabound{{\isasymGamma}}\ \isabound{B}\ {\isasymlongrightarrow}\ \isavar{Ty}\ {\isacharparenleft}{\kern0pt}\isaconst{gmlPlus}\ \isabound{A}\ \isabound{B}\ {\isacharhash}{\kern0pt}\ \isabound{{\isasymGamma}}{\isacharparenright}{\kern0pt}\ \isabound{C}\ {\isasymlongrightarrow}\ \isavar{TyEq}\ {\isacharparenleft}{\kern0pt}\isaconst{gmlPlus}\ \isabound{A}\ \isabound{B}\ {\isacharhash}{\kern0pt}\ \isabound{{\isasymGamma}}{\isacharparenright}{\kern0pt}\ \isabound{C}\ \isabound{C{\isacharprime}{\kern0pt}}\ {\isasymlongrightarrow}\ \isavar{ElEq}\ {\isacharparenleft}{\kern0pt}\isabound{A}\ {\isacharhash}{\kern0pt}\ \isabound{{\isasymGamma}}{\isacharparenright}{\kern0pt}\ \isabound{d}\ \isabound{d{\isacharprime}{\kern0pt}}\ {\isacharparenleft}{\kern0pt}\isaconst{gml{\isacharunderscore}{\kern0pt}mInl}\ \isabound{C}{\isacharparenright}{\kern0pt}\ {\isasymlongrightarrow}\ \isavar{ElEq}\ {\isacharparenleft}{\kern0pt}\isabound{B}\ {\isacharhash}{\kern0pt}\ \isabound{{\isasymGamma}}{\isacharparenright}{\kern0pt}\ \isabound{e}\ \isabound{e{\isacharprime}{\kern0pt}}\ {\isacharparenleft}{\kern0pt}\isaconst{gml{\isacharunderscore}{\kern0pt}mInr}\ \isabound{C}{\isacharparenright}{\kern0pt}\ {\isasymlongrightarrow}\ \isavar{ElEq}\ \isabound{{\isasymGamma}}\ \isabound{c}\ \isabound{c{\isacharprime}{\kern0pt}}\ {\isacharparenleft}{\kern0pt}\isaconst{gmlPlus}\ \isabound{A}\ \isabound{B}{\isacharparenright}{\kern0pt}\ {\isasymlongrightarrow}\ \isavar{ElEq}\ \isabound{{\isasymGamma}}\ {\isacharparenleft}{\kern0pt}\isaconst{gmlCase}\ \isabound{C}\ \isabound{d}\ \isabound{e}\ \isabound{c}{\isacharparenright}{\kern0pt}\ {\isacharparenleft}{\kern0pt}\isaconst{gmlCase}\ \isabound{C{\isacharprime}{\kern0pt}}\ \isabound{d{\isacharprime}{\kern0pt}}\ \isabound{e{\isacharprime}{\kern0pt}}\ \isabound{c{\isacharprime}{\kern0pt}}{\isacharparenright}{\kern0pt}\ {\isacharparenleft}{\kern0pt}\isaconst{gml{\isacharunderscore}{\kern0pt}instT}\ \isabound{c}\ \isabound{C}{\isacharparenright}{\kern0pt}{\isacharparenright}{\kern0pt}{\isacharparenright}{\kern0pt}\ {\isasymand}\ {\isacharparenleft}{\kern0pt}{\isacharparenleft}{\kern0pt}{\isasymforall}\isabound{{\isasymGamma}}\ \isabound{A}\ \isabound{B}\ \isabound{C}\ \isabound{d}\ \isabound{e}\ \isabound{a}{\isachardot}{\kern0pt}\ \isavar{Ty}\ \isabound{{\isasymGamma}}\ \isabound{A}\ {\isasymlongrightarrow}\ \isavar{Ty}\ \isabound{{\isasymGamma}}\ \isabound{B}\ {\isasymlongrightarrow}\ \isavar{Ty}\ {\isacharparenleft}{\kern0pt}\isaconst{gmlPlus}\ \isabound{A}\ \isabound{B}\ {\isacharhash}{\kern0pt}\ \isabound{{\isasymGamma}}{\isacharparenright}{\kern0pt}\ \isabound{C}\ {\isasymlongrightarrow}\ \isavar{El}\ {\isacharparenleft}{\kern0pt}\isabound{A}\ {\isacharhash}{\kern0pt}\ \isabound{{\isasymGamma}}{\isacharparenright}{\kern0pt}\ \isabound{d}\ {\isacharparenleft}{\kern0pt}\isaconst{gml{\isacharunderscore}{\kern0pt}mInl}\ \isabound{C}{\isacharparenright}{\kern0pt}\ {\isasymlongrightarrow}\ \isavar{El}\ {\isacharparenleft}{\kern0pt}\isabound{B}\ {\isacharhash}{\kern0pt}\ \isabound{{\isasymGamma}}{\isacharparenright}{\kern0pt}\ \isabound{e}\ {\isacharparenleft}{\kern0pt}\isaconst{gml{\isacharunderscore}{\kern0pt}mInr}\ \isabound{C}{\isacharparenright}{\kern0pt}\ {\isasymlongrightarrow}\ \isavar{El}\ \isabound{{\isasymGamma}}\ \isabound{a}\ \isabound{A}\ {\isasymlongrightarrow}\ \isavar{ElEq}\ \isabound{{\isasymGamma}}\ {\isacharparenleft}{\kern0pt}\isaconst{gmlCase}\ \isabound{C}\ \isabound{d}\ \isabound{e}\ {\isacharparenleft}{\kern0pt}\isaconst{gmlInl}\ \isabound{a}{\isacharparenright}{\kern0pt}{\isacharparenright}{\kern0pt}\ {\isacharparenleft}{\kern0pt}\isaconst{gml{\isacharunderscore}{\kern0pt}instO}\ \isabound{a}\ \isabound{d}{\isacharparenright}{\kern0pt}\ {\isacharparenleft}{\kern0pt}\isaconst{gml{\isacharunderscore}{\kern0pt}instT}\ {\isacharparenleft}{\kern0pt}\isaconst{gmlInl}\ \isabound{a}{\isacharparenright}{\kern0pt}\ \isabound{C}{\isacharparenright}{\kern0pt}{\isacharparenright}{\kern0pt}\ {\isasymand}\ {\isacharparenleft}{\kern0pt}{\isasymforall}\isabound{{\isasymGamma}}\ \isabound{A}\ \isabound{B}\ \isabound{C}\ \isabound{d}\ \isabound{e}\ \isabound{b}{\isachardot}{\kern0pt}\ \isavar{Ty}\ \isabound{{\isasymGamma}}\ \isabound{A}\ {\isasymlongrightarrow}\ \isavar{Ty}\ \isabound{{\isasymGamma}}\ \isabound{B}\ {\isasymlongrightarrow}\ \isavar{Ty}\ {\isacharparenleft}{\kern0pt}\isaconst{gmlPlus}\ \isabound{A}\ \isabound{B}\ {\isacharhash}{\kern0pt}\ \isabound{{\isasymGamma}}{\isacharparenright}{\kern0pt}\ \isabound{C}\ {\isasymlongrightarrow}\ \isavar{El}\ {\isacharparenleft}{\kern0pt}\isabound{A}\ {\isacharhash}{\kern0pt}\ \isabound{{\isasymGamma}}{\isacharparenright}{\kern0pt}\ \isabound{d}\ {\isacharparenleft}{\kern0pt}\isaconst{gml{\isacharunderscore}{\kern0pt}mInl}\ \isabound{C}{\isacharparenright}{\kern0pt}\ {\isasymlongrightarrow}\ \isavar{El}\ {\isacharparenleft}{\kern0pt}\isabound{B}\ {\isacharhash}{\kern0pt}\ \isabound{{\isasymGamma}}{\isacharparenright}{\kern0pt}\ \isabound{e}\ {\isacharparenleft}{\kern0pt}\isaconst{gml{\isacharunderscore}{\kern0pt}mInr}\ \isabound{C}{\isacharparenright}{\kern0pt}\ {\isasymlongrightarrow}\ \isavar{El}\ \isabound{{\isasymGamma}}\ \isabound{b}\ \isabound{B}\ {\isasymlongrightarrow}\ \isavar{ElEq}\ \isabound{{\isasymGamma}}\ {\isacharparenleft}{\kern0pt}\isaconst{gmlCase}\ \isabound{C}\ \isabound{d}\ \isabound{e}\ {\isacharparenleft}{\kern0pt}\isaconst{gmlInr}\ \isabound{b}{\isacharparenright}{\kern0pt}{\isacharparenright}{\kern0pt}\ {\isacharparenleft}{\kern0pt}\isaconst{gml{\isacharunderscore}{\kern0pt}instO}\ \isabound{b}\ \isabound{e}{\isacharparenright}{\kern0pt}\ {\isacharparenleft}{\kern0pt}\isaconst{gml{\isacharunderscore}{\kern0pt}instT}\ {\isacharparenleft}{\kern0pt}\isaconst{gmlInr}\ \isabound{b}{\isacharparenright}{\kern0pt}\ \isabound{C}{\isacharparenright}{\kern0pt}{\isacharparenright}{\kern0pt}{\isacharparenright}{\kern0pt}\ {\isasymand}\ {\isacharparenleft}{\kern0pt}{\isasymforall}\isabound{{\isasymGamma}}\ \isabound{A}\ \isabound{a}\ \isabound{b}{\isachardot}{\kern0pt}\ \isavar{Ty}\ \isabound{{\isasymGamma}}\ \isabound{A}\ {\isasymlongrightarrow}\ \isavar{El}\ \isabound{{\isasymGamma}}\ \isabound{a}\ \isabound{A}\ {\isasymlongrightarrow}\ \isavar{El}\ \isabound{{\isasymGamma}}\ \isabound{b}\ \isabound{A}\ {\isasymlongrightarrow}\ \isavar{Ty}\ \isabound{{\isasymGamma}}\ {\isacharparenleft}{\kern0pt}\isaconst{gmlId}\ \isabound{A}\ \isabound{a}\ \isabound{b}{\isacharparenright}{\kern0pt}{\isacharparenright}{\kern0pt}\ {\isasymand}\ {\isacharparenleft}{\kern0pt}{\isasymforall}\isabound{{\isasymGamma}}\ \isabound{A}\ \isabound{A{\isacharprime}{\kern0pt}}\ \isabound{a}\ \isabound{a{\isacharprime}{\kern0pt}}\ \isabound{b}\ \isabound{b{\isacharprime}{\kern0pt}}{\isachardot}{\kern0pt}\ \isavar{TyEq}\ \isabound{{\isasymGamma}}\ \isabound{A}\ \isabound{A{\isacharprime}{\kern0pt}}\ {\isasymlongrightarrow}\ \isavar{ElEq}\ \isabound{{\isasymGamma}}\ \isabound{a}\ \isabound{a{\isacharprime}{\kern0pt}}\ \isabound{A}\ {\isasymlongrightarrow}\ \isavar{ElEq}\ \isabound{{\isasymGamma}}\ \isabound{b}\ \isabound{b{\isacharprime}{\kern0pt}}\ \isabound{A}\ {\isasymlongrightarrow}\ \isavar{TyEq}\ \isabound{{\isasymGamma}}\ {\isacharparenleft}{\kern0pt}\isaconst{gmlId}\ \isabound{A}\ \isabound{a}\ \isabound{b}{\isacharparenright}{\kern0pt}\ {\isacharparenleft}{\kern0pt}\isaconst{gmlId}\ \isabound{A{\isacharprime}{\kern0pt}}\ \isabound{a{\isacharprime}{\kern0pt}}\ \isabound{b{\isacharprime}{\kern0pt}}{\isacharparenright}{\kern0pt}{\isacharparenright}{\kern0pt}{\isacharparenright}{\kern0pt}\ {\isasymand}\ {\isacharparenleft}{\kern0pt}{\isacharparenleft}{\kern0pt}{\isacharparenleft}{\kern0pt}{\isasymforall}\isabound{{\isasymGamma}}\ \isabound{a}\ \isabound{A}{\isachardot}{\kern0pt}\ \isavar{El}\ \isabound{{\isasymGamma}}\ \isabound{a}\ \isabound{A}\ {\isasymlongrightarrow}\ \isavar{El}\ \isabound{{\isasymGamma}}\ \isaconst{gmlRefl}\ {\isacharparenleft}{\kern0pt}\isaconst{gmlId}\ \isabound{A}\ \isabound{a}\ \isabound{a}{\isacharparenright}{\kern0pt}{\isacharparenright}{\kern0pt}\ {\isasymand}\ {\isacharparenleft}{\kern0pt}{\isasymforall}\isabound{{\isasymGamma}}\ \isabound{c}\ \isabound{A}\ \isabound{a}\ \isabound{b}{\isachardot}{\kern0pt}\ \isavar{El}\ \isabound{{\isasymGamma}}\ \isabound{c}\ {\isacharparenleft}{\kern0pt}\isaconst{gmlId}\ \isabound{A}\ \isabound{a}\ \isabound{b}{\isacharparenright}{\kern0pt}\ {\isasymlongrightarrow}\ \isavar{El}\ \isabound{{\isasymGamma}}\ \isabound{a}\ \isabound{A}\ {\isasymlongrightarrow}\ \isavar{El}\ \isabound{{\isasymGamma}}\ \isabound{b}\ \isabound{A}\ {\isasymlongrightarrow}\ \isavar{ElEq}\ \isabound{{\isasymGamma}}\ \isabound{a}\ \isabound{b}\ \isabound{A}{\isacharparenright}{\kern0pt}{\isacharparenright}{\kern0pt}\ {\isasymand}\ {\isacharparenleft}{\kern0pt}{\isasymforall}\isabound{{\isasymGamma}}\ \isabound{c}\ \isabound{A}\ \isabound{a}\ \isabound{b}{\isachardot}{\kern0pt}\ \isavar{El}\ \isabound{{\isasymGamma}}\ \isabound{c}\ {\isacharparenleft}{\kern0pt}\isaconst{gmlId}\ \isabound{A}\ \isabound{a}\ \isabound{b}{\isacharparenright}{\kern0pt}\ {\isasymlongrightarrow}\ \isavar{El}\ \isabound{{\isasymGamma}}\ \isabound{a}\ \isabound{A}\ {\isasymlongrightarrow}\ \isavar{El}\ \isabound{{\isasymGamma}}\ \isabound{b}\ \isabound{A}\ {\isasymlongrightarrow}\ \isavar{ElEq}\ \isabound{{\isasymGamma}}\ \isabound{c}\ \isaconst{gmlRefl}\ {\isacharparenleft}{\kern0pt}\isaconst{gmlId}\ \isabound{A}\ \isabound{a}\ \isabound{b}{\isacharparenright}{\kern0pt}{\isacharparenright}{\kern0pt}\ {\isasymand}\ {\isacharparenleft}{\kern0pt}{\isasymforall}\isabound{{\isasymGamma}}\ \isabound{k}{\isachardot}{\kern0pt}\ \isavar{Ty}\ \isabound{{\isasymGamma}}\ {\isacharparenleft}{\kern0pt}\isaconst{gmlFin}\ \isabound{k}{\isacharparenright}{\kern0pt}{\isacharparenright}{\kern0pt}{\isacharparenright}{\kern0pt}\ {\isasymand}\ {\isacharparenleft}{\kern0pt}{\isacharparenleft}{\kern0pt}{\isasymforall}\isabound{m}\ \isabound{k}\ \isabound{{\isasymGamma}}{\isachardot}{\kern0pt}\ \isabound{m}\ {\isacharless}{\kern0pt}\ \isabound{k}\ {\isasymlongrightarrow}\ \isavar{El}\ \isabound{{\isasymGamma}}\ {\isacharparenleft}{\kern0pt}\isaconst{gmlFinEl}\ \isabound{k}\ \isabound{m}{\isacharparenright}{\kern0pt}\ {\isacharparenleft}{\kern0pt}\isaconst{gmlFin}\ \isabound{k}{\isacharparenright}{\kern0pt}{\isacharparenright}{\kern0pt}\ {\isasymand}\ {\isacharparenleft}{\kern0pt}{\isasymforall}\isabound{k}\ \isabound{{\isasymGamma}}\ \isabound{C}\ \isabound{cs}\ \isabound{c}{\isachardot}{\kern0pt}\ \isavar{Ty}\ {\isacharparenleft}{\kern0pt}\isaconst{gmlFin}\ \isabound{k}\ {\isacharhash}{\kern0pt}\ \isabound{{\isasymGamma}}{\isacharparenright}{\kern0pt}\ \isabound{C}\ {\isasymlongrightarrow}\ \isaconst{length}\ \isabound{cs}\ {\isacharequal}{\kern0pt}\ \isabound{k}\ {\isasymlongrightarrow}\ {\isacharparenleft}{\kern0pt}{\isasymforall}\isabound{m}{\isacharless}{\kern0pt}\isabound{k}{\isachardot}{\kern0pt}\ \isavar{El}\ \isabound{{\isasymGamma}}\ {\isacharparenleft}{\kern0pt}\isabound{cs}\ {\isacharbang}{\kern0pt}\ \isabound{m}{\isacharparenright}{\kern0pt}\ {\isacharparenleft}{\kern0pt}\isaconst{gml{\isacharunderscore}{\kern0pt}instT}\ {\isacharparenleft}{\kern0pt}\isaconst{gmlFinEl}\ \isabound{k}\ \isabound{m}{\isacharparenright}{\kern0pt}\ \isabound{C}{\isacharparenright}{\kern0pt}{\isacharparenright}{\kern0pt}\ {\isasymlongrightarrow}\ \isavar{El}\ \isabound{{\isasymGamma}}\ \isabound{c}\ {\isacharparenleft}{\kern0pt}\isaconst{gmlFin}\ \isabound{k}{\isacharparenright}{\kern0pt}\ {\isasymlongrightarrow}\ \isavar{El}\ \isabound{{\isasymGamma}}\ {\isacharparenleft}{\kern0pt}\isaconst{gmlFinRec}\ \isabound{k}\ \isabound{C}\ \isabound{cs}\ \isabound{c}{\isacharparenright}{\kern0pt}\ {\isacharparenleft}{\kern0pt}\isaconst{gml{\isacharunderscore}{\kern0pt}instT}\ \isabound{c}\ \isabound{C}{\isacharparenright}{\kern0pt}{\isacharparenright}{\kern0pt}{\isacharparenright}{\kern0pt}\ {\isasymand}\ {\isacharparenleft}{\kern0pt}{\isasymforall}\isabound{k}\ \isabound{{\isasymGamma}}\ \isabound{C}\ \isabound{C{\isacharprime}{\kern0pt}}\ \isabound{cs}\ \isabound{cs{\isacharprime}{\kern0pt}}\ \isabound{c}\ \isabound{c{\isacharprime}{\kern0pt}}{\isachardot}{\kern0pt}\ \isavar{Ty}\ {\isacharparenleft}{\kern0pt}\isaconst{gmlFin}\ \isabound{k}\ {\isacharhash}{\kern0pt}\ \isabound{{\isasymGamma}}{\isacharparenright}{\kern0pt}\ \isabound{C}\ {\isasymlongrightarrow}\ \isavar{TyEq}\ {\isacharparenleft}{\kern0pt}\isaconst{gmlFin}\ \isabound{k}\ {\isacharhash}{\kern0pt}\ \isabound{{\isasymGamma}}{\isacharparenright}{\kern0pt}\ \isabound{C}\ \isabound{C{\isacharprime}{\kern0pt}}\ {\isasymlongrightarrow}\ \isaconst{length}\ \isabound{cs}\ {\isacharequal}{\kern0pt}\ \isabound{k}\ {\isasymlongrightarrow}\ \isaconst{length}\ \isabound{cs{\isacharprime}{\kern0pt}}\ {\isacharequal}{\kern0pt}\ \isabound{k}\ {\isasymlongrightarrow}\ {\isacharparenleft}{\kern0pt}{\isasymforall}\isabound{m}{\isacharless}{\kern0pt}\isabound{k}{\isachardot}{\kern0pt}\ \isavar{ElEq}\ \isabound{{\isasymGamma}}\ {\isacharparenleft}{\kern0pt}\isabound{cs}\ {\isacharbang}{\kern0pt}\ \isabound{m}{\isacharparenright}{\kern0pt}\ {\isacharparenleft}{\kern0pt}\isabound{cs{\isacharprime}{\kern0pt}}\ {\isacharbang}{\kern0pt}\ \isabound{m}{\isacharparenright}{\kern0pt}\ {\isacharparenleft}{\kern0pt}\isaconst{gml{\isacharunderscore}{\kern0pt}instT}\ {\isacharparenleft}{\kern0pt}\isaconst{gmlFinEl}\ \isabound{k}\ \isabound{m}{\isacharparenright}{\kern0pt}\ \isabound{C}{\isacharparenright}{\kern0pt}{\isacharparenright}{\kern0pt}\ {\isasymlongrightarrow}\ \isavar{ElEq}\ \isabound{{\isasymGamma}}\ \isabound{c}\ \isabound{c{\isacharprime}{\kern0pt}}\ {\isacharparenleft}{\kern0pt}\isaconst{gmlFin}\ \isabound{k}{\isacharparenright}{\kern0pt}\ {\isasymlongrightarrow}\ \isavar{ElEq}\ \isabound{{\isasymGamma}}\ {\isacharparenleft}{\kern0pt}\isaconst{gmlFinRec}\ \isabound{k}\ \isabound{C}\ \isabound{cs}\ \isabound{c}{\isacharparenright}{\kern0pt}\ {\isacharparenleft}{\kern0pt}\isaconst{gmlFinRec}\ \isabound{k}\ \isabound{C{\isacharprime}{\kern0pt}}\ \isabound{cs{\isacharprime}{\kern0pt}}\ \isabound{c{\isacharprime}{\kern0pt}}{\isacharparenright}{\kern0pt}\ {\isacharparenleft}{\kern0pt}\isaconst{gml{\isacharunderscore}{\kern0pt}instT}\ \isabound{c}\ \isabound{C}{\isacharparenright}{\kern0pt}{\isacharparenright}{\kern0pt}\ {\isasymand}\ {\isacharparenleft}{\kern0pt}{\isasymforall}\isabound{k}\ \isabound{{\isasymGamma}}\ \isabound{C}\ \isabound{cs}\ \isabound{j}{\isachardot}{\kern0pt}\ \isavar{Ty}\ {\isacharparenleft}{\kern0pt}\isaconst{gmlFin}\ \isabound{k}\ {\isacharhash}{\kern0pt}\ \isabound{{\isasymGamma}}{\isacharparenright}{\kern0pt}\ \isabound{C}\ {\isasymlongrightarrow}\ \isaconst{length}\ \isabound{cs}\ {\isacharequal}{\kern0pt}\ \isabound{k}\ {\isasymlongrightarrow}\ {\isacharparenleft}{\kern0pt}{\isasymforall}\isabound{m}{\isacharless}{\kern0pt}\isabound{k}{\isachardot}{\kern0pt}\ \isavar{El}\ \isabound{{\isasymGamma}}\ {\isacharparenleft}{\kern0pt}\isabound{cs}\ {\isacharbang}{\kern0pt}\ \isabound{m}{\isacharparenright}{\kern0pt}\ {\isacharparenleft}{\kern0pt}\isaconst{gml{\isacharunderscore}{\kern0pt}instT}\ {\isacharparenleft}{\kern0pt}\isaconst{gmlFinEl}\ \isabound{k}\ \isabound{m}{\isacharparenright}{\kern0pt}\ \isabound{C}{\isacharparenright}{\kern0pt}{\isacharparenright}{\kern0pt}\ {\isasymlongrightarrow}\ \isabound{j}\ {\isacharless}{\kern0pt}\ \isabound{k}\ {\isasymlongrightarrow}\ \isavar{ElEq}\ \isabound{{\isasymGamma}}\ {\isacharparenleft}{\kern0pt}\isaconst{gmlFinRec}\ \isabound{k}\ \isabound{C}\ \isabound{cs}\ {\isacharparenleft}{\kern0pt}\isaconst{gmlFinEl}\ \isabound{k}\ \isabound{j}{\isacharparenright}{\kern0pt}{\isacharparenright}{\kern0pt}\ {\isacharparenleft}{\kern0pt}\isabound{cs}\ {\isacharbang}{\kern0pt}\ \isabound{j}{\isacharparenright}{\kern0pt}\ {\isacharparenleft}{\kern0pt}\isaconst{gml{\isacharunderscore}{\kern0pt}instT}\ {\isacharparenleft}{\kern0pt}\isaconst{gmlFinEl}\ \isabound{k}\ \isabound{j}{\isacharparenright}{\kern0pt}\ \isabound{C}{\isacharparenright}{\kern0pt}{\isacharparenright}{\kern0pt}}%
}%
\SNIP{Hybrids-Paper-Statements:thm:gz-fp-def-0}{%
\isakeywordONE{thm}\isamarkupfalse%
\ gz{\isacharunderscore}{\kern0pt}fp{\isacharunderscore}{\kern0pt}def%
\isanewline%
}%
\SNIP{Hybrids-Paper-Statements:thm:gz-fp-def-1}{%
\isa{\isaconst{gz{\isacharunderscore}{\kern0pt}fp}\ \isavar{mem}\ \isavar{memp}\ \isavar{mpair}\ \isavar{muni}\ \isavar{mpow}\ \isavar{mrep}\ \isavar{msep}\ \isavar{momg}\ \isavar{mch}\ \isavar{gzh}\ \isavar{gzv}\ {\isasymequiv}\ {\isacharparenleft}{\kern0pt}{\isacharparenleft}{\kern0pt}{\isasymforall}\isabound{{\isasymrho}}\ \isabound{t}\ \isabound{w}{\isachardot}{\kern0pt}\ \isaconst{gzf{\isacharunderscore}{\kern0pt}frm{\isachardot}{\kern0pt}gzOpH}\ \isavar{gzh}\ \isavar{gzv}\ \isabound{{\isasymrho}}\ \isabound{t}\ \isabound{w}\ {\isasymlongrightarrow}\ \isavar{gzh}\ \isabound{{\isasymrho}}\ \isabound{t}\ \isabound{w}{\isacharparenright}{\kern0pt}\ {\isasymand}\ {\isacharparenleft}{\kern0pt}{\isasymforall}\isabound{{\isasymrho}}\ \isabound{t}\ \isabound{r}{\isachardot}{\kern0pt}\ \isaconst{gzf{\isacharunderscore}{\kern0pt}frm{\isachardot}{\kern0pt}gzOpV}\ \isavar{mem}\ \isavar{memp}\ \isavar{mpair}\ \isavar{muni}\ \isavar{mpow}\ \isavar{mrep}\ \isavar{msep}\ \isavar{momg}\ \isavar{mch}\ \isavar{gzh}\ \isavar{gzv}\ \isabound{{\isasymrho}}\ \isabound{t}\ \isabound{r}\ {\isasymlongrightarrow}\ \isavar{gzv}\ \isabound{{\isasymrho}}\ \isabound{t}\ \isabound{r}{\isacharparenright}{\kern0pt}{\isacharparenright}{\kern0pt}\ {\isasymand}\ {\isacharparenleft}{\kern0pt}{\isasymforall}\isabound{{\isasymrho}}\ \isabound{t}\ \isabound{w}{\isachardot}{\kern0pt}\ \isavar{gzh}\ \isabound{{\isasymrho}}\ \isabound{t}\ \isabound{w}\ {\isasymlongrightarrow}\ \isaconst{gzf{\isacharunderscore}{\kern0pt}frm{\isachardot}{\kern0pt}gzOpH}\ \isavar{gzh}\ \isavar{gzv}\ \isabound{{\isasymrho}}\ \isabound{t}\ \isabound{w}{\isacharparenright}{\kern0pt}\ {\isasymand}\ {\isacharparenleft}{\kern0pt}{\isasymforall}\isabound{{\isasymrho}}\ \isabound{t}\ \isabound{r}{\isachardot}{\kern0pt}\ \isavar{gzv}\ \isabound{{\isasymrho}}\ \isabound{t}\ \isabound{r}\ {\isasymlongrightarrow}\ \isaconst{gzf{\isacharunderscore}{\kern0pt}frm{\isachardot}{\kern0pt}gzOpV}\ \isavar{mem}\ \isavar{memp}\ \isavar{mpair}\ \isavar{muni}\ \isavar{mpow}\ \isavar{mrep}\ \isavar{msep}\ \isavar{momg}\ \isavar{mch}\ \isavar{gzh}\ \isavar{gzv}\ \isabound{{\isasymrho}}\ \isabound{t}\ \isabound{r}{\isacharparenright}{\kern0pt}}%
}%
\SNIP{Hybrids-Paper-Statements:thm:gml-rules-def-0}{%
\isakeywordONE{thm}\isamarkupfalse%
\ gml{\isacharunderscore}{\kern0pt}rules{\isacharunderscore}{\kern0pt}def%
\isanewline%
}%
\SNIP{Hybrids-Paper-Statements:thm:gml-rules-def-1}{%
\isa{\isaconst{gml{\isacharunderscore}{\kern0pt}rules}\ \isavar{Ty}\ \isavar{TyEq}\ \isavar{El}\ \isavar{ElEq}\ \isavar{Mor}\ {\isasymequiv}\ \isaconst{gml{\isacharunderscore}{\kern0pt}rules{\isacharunderscore}{\kern0pt}fin}\ \isavar{Ty}\ \isavar{TyEq}\ \isavar{El}\ \isavar{ElEq}\ \isavar{Mor}\ {\isasymand}\ \isaconst{gml{\isacharunderscore}{\kern0pt}rules{\isacharunderscore}{\kern0pt}axioms}\ \isavar{Ty}\ \isavar{TyEq}\ \isavar{El}\ \isavar{ElEq}}%
}%
\SNIP{Hybrids-Paper-Statements:thm:gml-rules-axioms-def-0}{%
\isakeywordONE{thm}\isamarkupfalse%
\ gml{\isacharunderscore}{\kern0pt}rules{\isacharunderscore}{\kern0pt}axioms{\isacharunderscore}{\kern0pt}def%
\isanewline%
}%
\SNIP{Hybrids-Paper-Statements:thm:gml-rules-axioms-def-1}{%
\isa{\isaconst{gml{\isacharunderscore}{\kern0pt}rules{\isacharunderscore}{\kern0pt}axioms}\ \isavar{Ty}\ \isavar{TyEq}\ \isavar{El}\ \isavar{ElEq}\ {\isasymequiv}\ {\isacharparenleft}{\kern0pt}{\isacharparenleft}{\kern0pt}{\isacharparenleft}{\kern0pt}{\isasymforall}\isabound{{\isasymGamma}}{\isachardot}{\kern0pt}\ \isavar{Ty}\ \isabound{{\isasymGamma}}\ \isaconst{gmlNat}{\isacharparenright}{\kern0pt}\ {\isasymand}\ {\isacharparenleft}{\kern0pt}{\isasymforall}\isabound{{\isasymGamma}}{\isachardot}{\kern0pt}\ \isavar{El}\ \isabound{{\isasymGamma}}\ \isaconst{gmlZero}\ \isaconst{gmlNat}{\isacharparenright}{\kern0pt}{\isacharparenright}{\kern0pt}\ {\isasymand}\ {\isacharparenleft}{\kern0pt}{\isasymforall}\isabound{{\isasymGamma}}\ \isabound{n}{\isachardot}{\kern0pt}\ \isavar{El}\ \isabound{{\isasymGamma}}\ \isabound{n}\ \isaconst{gmlNat}\ {\isasymlongrightarrow}\ \isavar{El}\ \isabound{{\isasymGamma}}\ {\isacharparenleft}{\kern0pt}\isaconst{gmlSuc}\ \isabound{n}{\isacharparenright}{\kern0pt}\ \isaconst{gmlNat}{\isacharparenright}{\kern0pt}\ {\isasymand}\ {\isacharparenleft}{\kern0pt}{\isasymforall}\isabound{{\isasymGamma}}\ \isabound{n}\ \isabound{n{\isacharprime}{\kern0pt}}{\isachardot}{\kern0pt}\ \isavar{ElEq}\ \isabound{{\isasymGamma}}\ \isabound{n}\ \isabound{n{\isacharprime}{\kern0pt}}\ \isaconst{gmlNat}\ {\isasymlongrightarrow}\ \isavar{ElEq}\ \isabound{{\isasymGamma}}\ {\isacharparenleft}{\kern0pt}\isaconst{gmlSuc}\ \isabound{n}{\isacharparenright}{\kern0pt}\ {\isacharparenleft}{\kern0pt}\isaconst{gmlSuc}\ \isabound{n{\isacharprime}{\kern0pt}}{\isacharparenright}{\kern0pt}\ \isaconst{gmlNat}{\isacharparenright}{\kern0pt}{\isacharparenright}{\kern0pt}\ {\isasymand}\ {\isacharparenleft}{\kern0pt}{\isacharparenleft}{\kern0pt}{\isasymforall}\isabound{{\isasymGamma}}\ \isabound{C}\ \isabound{z}\ \isabound{s}\ \isabound{n}{\isachardot}{\kern0pt}\ \isavar{Ty}\ {\isacharparenleft}{\kern0pt}\isaconst{gmlNat}\ {\isacharhash}{\kern0pt}\ \isabound{{\isasymGamma}}{\isacharparenright}{\kern0pt}\ \isabound{C}\ {\isasymlongrightarrow}\ \isavar{El}\ \isabound{{\isasymGamma}}\ \isabound{z}\ {\isacharparenleft}{\kern0pt}\isaconst{gml{\isacharunderscore}{\kern0pt}instT}\ \isaconst{gmlZero}\ \isabound{C}{\isacharparenright}{\kern0pt}\ {\isasymlongrightarrow}\ \isavar{El}\ {\isacharparenleft}{\kern0pt}\isabound{C}\ {\isacharhash}{\kern0pt}\ \isaconst{gmlNat}\ {\isacharhash}{\kern0pt}\ \isabound{{\isasymGamma}}{\isacharparenright}{\kern0pt}\ \isabound{s}\ {\isacharparenleft}{\kern0pt}\isaconst{gml{\isacharunderscore}{\kern0pt}mSuc}\ \isabound{C}{\isacharparenright}{\kern0pt}\ {\isasymlongrightarrow}\ \isavar{El}\ \isabound{{\isasymGamma}}\ \isabound{n}\ \isaconst{gmlNat}\ {\isasymlongrightarrow}\ \isavar{El}\ \isabound{{\isasymGamma}}\ {\isacharparenleft}{\kern0pt}\isaconst{gmlRec}\ \isabound{C}\ \isabound{z}\ \isabound{s}\ \isabound{n}{\isacharparenright}{\kern0pt}\ {\isacharparenleft}{\kern0pt}\isaconst{gml{\isacharunderscore}{\kern0pt}instT}\ \isabound{n}\ \isabound{C}{\isacharparenright}{\kern0pt}{\isacharparenright}{\kern0pt}\ {\isasymand}\ {\isacharparenleft}{\kern0pt}{\isasymforall}\isabound{{\isasymGamma}}\ \isabound{C}\ \isabound{C{\isacharprime}{\kern0pt}}\ \isabound{z}\ \isabound{z{\isacharprime}{\kern0pt}}\ \isabound{s}\ \isabound{s{\isacharprime}{\kern0pt}}\ \isabound{n}\ \isabound{n{\isacharprime}{\kern0pt}}{\isachardot}{\kern0pt}\ \isavar{Ty}\ {\isacharparenleft}{\kern0pt}\isaconst{gmlNat}\ {\isacharhash}{\kern0pt}\ \isabound{{\isasymGamma}}{\isacharparenright}{\kern0pt}\ \isabound{C}\ {\isasymlongrightarrow}\ \isavar{TyEq}\ {\isacharparenleft}{\kern0pt}\isaconst{gmlNat}\ {\isacharhash}{\kern0pt}\ \isabound{{\isasymGamma}}{\isacharparenright}{\kern0pt}\ \isabound{C}\ \isabound{C{\isacharprime}{\kern0pt}}\ {\isasymlongrightarrow}\ \isavar{ElEq}\ \isabound{{\isasymGamma}}\ \isabound{z}\ \isabound{z{\isacharprime}{\kern0pt}}\ {\isacharparenleft}{\kern0pt}\isaconst{gml{\isacharunderscore}{\kern0pt}instT}\ \isaconst{gmlZero}\ \isabound{C}{\isacharparenright}{\kern0pt}\ {\isasymlongrightarrow}\ \isavar{ElEq}\ {\isacharparenleft}{\kern0pt}\isabound{C}\ {\isacharhash}{\kern0pt}\ \isaconst{gmlNat}\ {\isacharhash}{\kern0pt}\ \isabound{{\isasymGamma}}{\isacharparenright}{\kern0pt}\ \isabound{s}\ \isabound{s{\isacharprime}{\kern0pt}}\ {\isacharparenleft}{\kern0pt}\isaconst{gml{\isacharunderscore}{\kern0pt}mSuc}\ \isabound{C}{\isacharparenright}{\kern0pt}\ {\isasymlongrightarrow}\ \isavar{ElEq}\ \isabound{{\isasymGamma}}\ \isabound{n}\ \isabound{n{\isacharprime}{\kern0pt}}\ \isaconst{gmlNat}\ {\isasymlongrightarrow}\ \isavar{ElEq}\ \isabound{{\isasymGamma}}\ {\isacharparenleft}{\kern0pt}\isaconst{gmlRec}\ \isabound{C}\ \isabound{z}\ \isabound{s}\ \isabound{n}{\isacharparenright}{\kern0pt}\ {\isacharparenleft}{\kern0pt}\isaconst{gmlRec}\ \isabound{C{\isacharprime}{\kern0pt}}\ \isabound{z{\isacharprime}{\kern0pt}}\ \isabound{s{\isacharprime}{\kern0pt}}\ \isabound{n{\isacharprime}{\kern0pt}}{\isacharparenright}{\kern0pt}\ {\isacharparenleft}{\kern0pt}\isaconst{gml{\isacharunderscore}{\kern0pt}instT}\ \isabound{n}\ \isabound{C}{\isacharparenright}{\kern0pt}{\isacharparenright}{\kern0pt}{\isacharparenright}{\kern0pt}\ {\isasymand}\ {\isacharparenleft}{\kern0pt}{\isasymforall}\isabound{{\isasymGamma}}\ \isabound{C}\ \isabound{z}\ \isabound{s}{\isachardot}{\kern0pt}\ \isavar{Ty}\ {\isacharparenleft}{\kern0pt}\isaconst{gmlNat}\ {\isacharhash}{\kern0pt}\ \isabound{{\isasymGamma}}{\isacharparenright}{\kern0pt}\ \isabound{C}\ {\isasymlongrightarrow}\ \isavar{El}\ \isabound{{\isasymGamma}}\ \isabound{z}\ {\isacharparenleft}{\kern0pt}\isaconst{gml{\isacharunderscore}{\kern0pt}instT}\ \isaconst{gmlZero}\ \isabound{C}{\isacharparenright}{\kern0pt}\ {\isasymlongrightarrow}\ \isavar{El}\ {\isacharparenleft}{\kern0pt}\isabound{C}\ {\isacharhash}{\kern0pt}\ \isaconst{gmlNat}\ {\isacharhash}{\kern0pt}\ \isabound{{\isasymGamma}}{\isacharparenright}{\kern0pt}\ \isabound{s}\ {\isacharparenleft}{\kern0pt}\isaconst{gml{\isacharunderscore}{\kern0pt}mSuc}\ \isabound{C}{\isacharparenright}{\kern0pt}\ {\isasymlongrightarrow}\ \isavar{ElEq}\ \isabound{{\isasymGamma}}\ {\isacharparenleft}{\kern0pt}\isaconst{gmlRec}\ \isabound{C}\ \isabound{z}\ \isabound{s}\ \isaconst{gmlZero}{\isacharparenright}{\kern0pt}\ \isabound{z}\ {\isacharparenleft}{\kern0pt}\isaconst{gml{\isacharunderscore}{\kern0pt}instT}\ \isaconst{gmlZero}\ \isabound{C}{\isacharparenright}{\kern0pt}{\isacharparenright}{\kern0pt}\ {\isasymand}\ {\isacharparenleft}{\kern0pt}{\isasymforall}\isabound{{\isasymGamma}}\ \isabound{C}\ \isabound{z}\ \isabound{s}\ \isabound{n}{\isachardot}{\kern0pt}\ \isavar{Ty}\ {\isacharparenleft}{\kern0pt}\isaconst{gmlNat}\ {\isacharhash}{\kern0pt}\ \isabound{{\isasymGamma}}{\isacharparenright}{\kern0pt}\ \isabound{C}\ {\isasymlongrightarrow}\ \isavar{El}\ \isabound{{\isasymGamma}}\ \isabound{z}\ {\isacharparenleft}{\kern0pt}\isaconst{gml{\isacharunderscore}{\kern0pt}instT}\ \isaconst{gmlZero}\ \isabound{C}{\isacharparenright}{\kern0pt}\ {\isasymlongrightarrow}\ \isavar{El}\ {\isacharparenleft}{\kern0pt}\isabound{C}\ {\isacharhash}{\kern0pt}\ \isaconst{gmlNat}\ {\isacharhash}{\kern0pt}\ \isabound{{\isasymGamma}}{\isacharparenright}{\kern0pt}\ \isabound{s}\ {\isacharparenleft}{\kern0pt}\isaconst{gml{\isacharunderscore}{\kern0pt}mSuc}\ \isabound{C}{\isacharparenright}{\kern0pt}\ {\isasymlongrightarrow}\ \isavar{El}\ \isabound{{\isasymGamma}}\ \isabound{n}\ \isaconst{gmlNat}\ {\isasymlongrightarrow}\ \isavar{ElEq}\ \isabound{{\isasymGamma}}\ {\isacharparenleft}{\kern0pt}\isaconst{gmlRec}\ \isabound{C}\ \isabound{z}\ \isabound{s}\ {\isacharparenleft}{\kern0pt}\isaconst{gmlSuc}\ \isabound{n}{\isacharparenright}{\kern0pt}{\isacharparenright}{\kern0pt}\ {\isacharparenleft}{\kern0pt}\isaconst{gml{\isacharunderscore}{\kern0pt}inst{\isadigit{2}}O}\ \isabound{n}\ {\isacharparenleft}{\kern0pt}\isaconst{gmlRec}\ \isabound{C}\ \isabound{z}\ \isabound{s}\ \isabound{n}{\isacharparenright}{\kern0pt}\ \isabound{s}{\isacharparenright}{\kern0pt}\ {\isacharparenleft}{\kern0pt}\isaconst{gml{\isacharunderscore}{\kern0pt}instT}\ {\isacharparenleft}{\kern0pt}\isaconst{gmlSuc}\ \isabound{n}{\isacharparenright}{\kern0pt}\ \isabound{C}{\isacharparenright}{\kern0pt}{\isacharparenright}{\kern0pt}}%
}%
\SNIP{Hybrids-Paper-Statements:thm:gml-jfin-def-0}{%
\isakeywordONE{thm}\isamarkupfalse%
\ gml{\isacharunderscore}{\kern0pt}jfin{\isacharunderscore}{\kern0pt}def%
\isanewline%
}%
\SNIP{Hybrids-Paper-Statements:thm:gml-jfin-def-1}{%
\isa{\isaconst{gml{\isacharunderscore}{\kern0pt}jfin}\ \isavar{sS}\ \isavar{sEq}\ \isavar{sMem}\ \isavar{sAll}\ \isavar{W}\ \isavar{HS}\ \isavar{ent}\ \isavar{cT}\ \isavar{cO}\ \isavar{jsT}\ \isavar{jsO}\ \isavar{jV}\ \isavar{jlT}\ \isavar{jlO}\ \isavar{jiT}\ \isavar{jiO}\ \isavar{ji{\isadigit{2}}O}\ \isavar{gU}\ \isavar{gFin}\ \isavar{gFinEl}\ \isavar{gFinRec}\ \isavar{jFin}\ \isavar{jFinEl}\ \isavar{jFinRec}\ {\isasymequiv}\ \isaconst{gml{\isacharunderscore}{\kern0pt}jsig}\ \isavar{sS}\ \isavar{sEq}\ \isavar{sMem}\ \isavar{sAll}\ \isavar{W}\ \isavar{HS}\ \isavar{ent}\ \isavar{cT}\ \isavar{cO}\ \isavar{jsT}\ \isavar{jsO}\ \isavar{jV}\ \isavar{jlT}\ \isavar{jlO}\ \isavar{jiT}\ \isavar{jiO}\ \isavar{ji{\isadigit{2}}O}\ \isavar{gU}\ {\isasymand}\ \isaconst{gml{\isacharunderscore}{\kern0pt}afin}\ \isavar{sS}\ \isavar{sEq}\ \isavar{sMem}\ \isavar{sAll}\ \isavar{W}\ \isavar{HS}\ \isavar{ent}\ \isavar{gFin}\ \isavar{gFinEl}\ \isavar{gFinRec}\ {\isasymand}\ \isaconst{gml{\isacharunderscore}{\kern0pt}jfin{\isacharunderscore}{\kern0pt}axioms}\ \isavar{cT}\ \isavar{cO}\ \isavar{gFin}\ \isavar{gFinEl}\ \isavar{gFinRec}\ \isavar{jFin}\ \isavar{jFinEl}\ \isavar{jFinRec}}%
}%
\SNIP{Hybrids-Paper-Statements:thm:gml-jfin-axioms-def-0}{%
\isakeywordONE{thm}\isamarkupfalse%
\ gml{\isacharunderscore}{\kern0pt}jfin{\isacharunderscore}{\kern0pt}axioms{\isacharunderscore}{\kern0pt}def%
\isanewline%
}%
\SNIP{Hybrids-Paper-Statements:thm:gml-jfin-axioms-def-1}{%
\isa{\isaconst{gml{\isacharunderscore}{\kern0pt}jfin{\isacharunderscore}{\kern0pt}axioms}\ \isavar{cT}\ \isavar{cO}\ \isavar{gFin}\ \isavar{gFinEl}\ \isavar{gFinRec}\ \isavar{jFin}\ \isavar{jFinEl}\ \isavar{jFinRec}\ {\isasymequiv}\ {\isacharparenleft}{\kern0pt}{\isasymforall}\isabound{{\isasymtau}}\ \isabound{u}\ \isabound{k}{\isachardot}{\kern0pt}\ \isavar{cT}\ \isabound{{\isasymtau}}\ \isabound{u}\ {\isacharparenleft}{\kern0pt}\isavar{jFin}\ \isabound{k}{\isacharparenright}{\kern0pt}\ {\isacharequal}{\kern0pt}\ \isavar{gFin}\ \isabound{k}{\isacharparenright}{\kern0pt}\ {\isasymand}\ {\isacharparenleft}{\kern0pt}{\isasymforall}\isabound{{\isasymtau}}\ \isabound{u}\ \isabound{k}\ \isabound{m}{\isachardot}{\kern0pt}\ \isavar{cO}\ \isabound{{\isasymtau}}\ \isabound{u}\ {\isacharparenleft}{\kern0pt}\isavar{jFinEl}\ \isabound{k}\ \isabound{m}{\isacharparenright}{\kern0pt}\ {\isacharequal}{\kern0pt}\ \isavar{gFinEl}\ \isabound{k}\ \isabound{m}{\isacharparenright}{\kern0pt}\ {\isasymand}\ {\isacharparenleft}{\kern0pt}{\isasymforall}\isabound{{\isasymtau}}\ \isabound{u}\ \isabound{k}\ \isabound{C}\ \isabound{cs}\ \isabound{c}{\isachardot}{\kern0pt}\ \isavar{cO}\ \isabound{{\isasymtau}}\ \isabound{u}\ {\isacharparenleft}{\kern0pt}\isavar{jFinRec}\ \isabound{k}\ \isabound{C}\ \isabound{cs}\ \isabound{c}{\isacharparenright}{\kern0pt}\ {\isacharequal}{\kern0pt}\ \isavar{gFinRec}\ \isabound{k}\ {\isacharparenleft}{\kern0pt}\isavar{cT}\ {\isacharparenleft}{\kern0pt}\isaconst{subf{\isacharunderscore}{\kern0pt}lift}\ {\isadigit{0}}\ {\isacharparenleft}{\kern0pt}\isaconst{Suc}\ {\isadigit{0}}{\isacharparenright}{\kern0pt}\ \isabound{{\isasymtau}}{\isacharparenright}{\kern0pt}\ {\isacharparenleft}{\kern0pt}\isaconst{lift}\ {\isadigit{0}}\ {\isacharparenleft}{\kern0pt}\isaconst{Suc}\ {\isadigit{0}}{\isacharparenright}{\kern0pt}\ \isabound{u}{\isacharparenright}{\kern0pt}\ \isabound{C}{\isacharparenright}{\kern0pt}\ {\isacharparenleft}{\kern0pt}\isaconst{map}\ {\isacharparenleft}{\kern0pt}\isavar{cO}\ \isabound{{\isasymtau}}\ \isabound{u}{\isacharparenright}{\kern0pt}\ \isabound{cs}{\isacharparenright}{\kern0pt}\ {\isacharparenleft}{\kern0pt}\isavar{cO}\ \isabound{{\isasymtau}}\ \isabound{u}\ \isabound{c}{\isacharparenright}{\kern0pt}{\isacharparenright}{\kern0pt}}%
}%
\SNIP{Hybrids-Paper-Statements:thm:gml-jid-def-0}{%
\isakeywordONE{thm}\isamarkupfalse%
\ gml{\isacharunderscore}{\kern0pt}jid{\isacharunderscore}{\kern0pt}def%
\isanewline%
}%
\SNIP{Hybrids-Paper-Statements:thm:gml-jid-def-1}{%
\isa{\isaconst{gml{\isacharunderscore}{\kern0pt}jid}\ \isavar{sS}\ \isavar{sEq}\ \isavar{sMem}\ \isavar{sAll}\ \isavar{W}\ \isavar{HS}\ \isavar{ent}\ \isavar{cT}\ \isavar{cO}\ \isavar{jsT}\ \isavar{jsO}\ \isavar{jV}\ \isavar{jlT}\ \isavar{jlO}\ \isavar{jiT}\ \isavar{jiO}\ \isavar{ji{\isadigit{2}}O}\ \isavar{gU}\ \isavar{gId}\ \isavar{gRefl}\ \isavar{jId}\ \isavar{jRefl}\ {\isasymequiv}\ \isaconst{gml{\isacharunderscore}{\kern0pt}jsig}\ \isavar{sS}\ \isavar{sEq}\ \isavar{sMem}\ \isavar{sAll}\ \isavar{W}\ \isavar{HS}\ \isavar{ent}\ \isavar{cT}\ \isavar{cO}\ \isavar{jsT}\ \isavar{jsO}\ \isavar{jV}\ \isavar{jlT}\ \isavar{jlO}\ \isavar{jiT}\ \isavar{jiO}\ \isavar{ji{\isadigit{2}}O}\ \isavar{gU}\ {\isasymand}\ \isaconst{gml{\isacharunderscore}{\kern0pt}aid}\ \isavar{sS}\ \isavar{sEq}\ \isavar{sMem}\ \isavar{sAll}\ \isavar{W}\ \isavar{HS}\ \isavar{ent}\ \isavar{gId}\ \isavar{gRefl}\ {\isasymand}\ \isaconst{gml{\isacharunderscore}{\kern0pt}jid{\isacharunderscore}{\kern0pt}axioms}\ \isavar{cT}\ \isavar{cO}\ \isavar{gId}\ \isavar{gRefl}\ \isavar{jId}\ \isavar{jRefl}}%
}%
\SNIP{Hybrids-Paper-Statements:thm:gml-jid-axioms-def-0}{%
\isakeywordONE{thm}\isamarkupfalse%
\ gml{\isacharunderscore}{\kern0pt}jid{\isacharunderscore}{\kern0pt}axioms{\isacharunderscore}{\kern0pt}def%
\isanewline%
}%
\SNIP{Hybrids-Paper-Statements:thm:gml-jid-axioms-def-1}{%
\isa{\isaconst{gml{\isacharunderscore}{\kern0pt}jid{\isacharunderscore}{\kern0pt}axioms}\ \isavar{cT}\ \isavar{cO}\ \isavar{gId}\ \isavar{gRefl}\ \isavar{jId}\ \isavar{jRefl}\ {\isasymequiv}\ {\isacharparenleft}{\kern0pt}{\isasymforall}\isabound{{\isasymtau}}\ \isabound{u}\ \isabound{A}\ \isabound{a}\ \isabound{b}{\isachardot}{\kern0pt}\ \isavar{cT}\ \isabound{{\isasymtau}}\ \isabound{u}\ {\isacharparenleft}{\kern0pt}\isavar{jId}\ \isabound{A}\ \isabound{a}\ \isabound{b}{\isacharparenright}{\kern0pt}\ {\isacharequal}{\kern0pt}\ \isavar{gId}\ {\isacharparenleft}{\kern0pt}\isavar{cT}\ \isabound{{\isasymtau}}\ \isabound{u}\ \isabound{A}{\isacharparenright}{\kern0pt}\ {\isacharparenleft}{\kern0pt}\isavar{cO}\ \isabound{{\isasymtau}}\ \isabound{u}\ \isabound{a}{\isacharparenright}{\kern0pt}\ {\isacharparenleft}{\kern0pt}\isavar{cO}\ \isabound{{\isasymtau}}\ \isabound{u}\ \isabound{b}{\isacharparenright}{\kern0pt}{\isacharparenright}{\kern0pt}\ {\isasymand}\ {\isacharparenleft}{\kern0pt}{\isasymforall}\isabound{{\isasymtau}}\ \isabound{u}{\isachardot}{\kern0pt}\ \isavar{cO}\ \isabound{{\isasymtau}}\ \isabound{u}\ \isavar{jRefl}\ {\isacharequal}{\kern0pt}\ \isavar{gRefl}{\isacharparenright}{\kern0pt}}%
}%
\SNIP{Hybrids-Paper-Statements:thm:gml-jnat-def-0}{%
\isakeywordONE{thm}\isamarkupfalse%
\ gml{\isacharunderscore}{\kern0pt}jnat{\isacharunderscore}{\kern0pt}def%
\isanewline%
}%
\SNIP{Hybrids-Paper-Statements:thm:gml-jnat-def-1}{%
\isa{\isaconst{gml{\isacharunderscore}{\kern0pt}jnat}\ \isavar{sS}\ \isavar{sEq}\ \isavar{sMem}\ \isavar{sAll}\ \isavar{W}\ \isavar{HS}\ \isavar{ent}\ \isavar{cT}\ \isavar{cO}\ \isavar{jsT}\ \isavar{jsO}\ \isavar{jV}\ \isavar{jlT}\ \isavar{jlO}\ \isavar{jiT}\ \isavar{jiO}\ \isavar{ji{\isadigit{2}}O}\ \isavar{gU}\ \isavar{gNat}\ \isavar{gZero}\ \isavar{gSuc}\ \isavar{gRec}\ \isavar{jNat}\ \isavar{jZero}\ \isavar{jSuc}\ \isavar{jRec}\ \isavar{jmSuc}\ {\isasymequiv}\ \isaconst{gml{\isacharunderscore}{\kern0pt}jsig}\ \isavar{sS}\ \isavar{sEq}\ \isavar{sMem}\ \isavar{sAll}\ \isavar{W}\ \isavar{HS}\ \isavar{ent}\ \isavar{cT}\ \isavar{cO}\ \isavar{jsT}\ \isavar{jsO}\ \isavar{jV}\ \isavar{jlT}\ \isavar{jlO}\ \isavar{jiT}\ \isavar{jiO}\ \isavar{ji{\isadigit{2}}O}\ \isavar{gU}\ {\isasymand}\ \isaconst{gml{\isacharunderscore}{\kern0pt}anat}\ \isavar{sS}\ \isavar{sEq}\ \isavar{sMem}\ \isavar{sAll}\ \isavar{W}\ \isavar{HS}\ \isavar{ent}\ \isavar{gNat}\ \isavar{gZero}\ \isavar{gSuc}\ \isavar{gRec}\ {\isasymand}\ \isaconst{gml{\isacharunderscore}{\kern0pt}jnat{\isacharunderscore}{\kern0pt}axioms}\ \isavar{cT}\ \isavar{cO}\ \isavar{jsT}\ \isavar{jV}\ \isavar{gNat}\ \isavar{gZero}\ \isavar{gSuc}\ \isavar{gRec}\ \isavar{jNat}\ \isavar{jZero}\ \isavar{jSuc}\ \isavar{jRec}\ \isavar{jmSuc}}%
}%
\SNIP{Hybrids-Paper-Statements:thm:gml-jnat-axioms-def-0}{%
\isakeywordONE{thm}\isamarkupfalse%
\ gml{\isacharunderscore}{\kern0pt}jnat{\isacharunderscore}{\kern0pt}axioms{\isacharunderscore}{\kern0pt}def%
\isanewline%
}%
\SNIP{Hybrids-Paper-Statements:thm:gml-jnat-axioms-def-1}{%
\isa{\isaconst{gml{\isacharunderscore}{\kern0pt}jnat{\isacharunderscore}{\kern0pt}axioms}\ \isavar{cT}\ \isavar{cO}\ \isavar{jsT}\ \isavar{jV}\ \isavar{gNat}\ \isavar{gZero}\ \isavar{gSuc}\ \isavar{gRec}\ \isavar{jNat}\ \isavar{jZero}\ \isavar{jSuc}\ \isavar{jRec}\ \isavar{jmSuc}\ {\isasymequiv}\ {\isacharparenleft}{\kern0pt}{\isacharparenleft}{\kern0pt}{\isasymforall}\isabound{{\isasymtau}}\ \isabound{u}{\isachardot}{\kern0pt}\ \isavar{cT}\ \isabound{{\isasymtau}}\ \isabound{u}\ \isavar{jNat}\ {\isacharequal}{\kern0pt}\ \isavar{gNat}{\isacharparenright}{\kern0pt}\ {\isasymand}\ {\isacharparenleft}{\kern0pt}{\isasymforall}\isabound{{\isasymtau}}\ \isabound{u}{\isachardot}{\kern0pt}\ \isavar{cO}\ \isabound{{\isasymtau}}\ \isabound{u}\ \isavar{jZero}\ {\isacharequal}{\kern0pt}\ \isavar{gZero}{\isacharparenright}{\kern0pt}{\isacharparenright}{\kern0pt}\ {\isasymand}\ {\isacharparenleft}{\kern0pt}{\isasymforall}\isabound{{\isasymtau}}\ \isabound{u}\ \isabound{n}{\isachardot}{\kern0pt}\ \isavar{cO}\ \isabound{{\isasymtau}}\ \isabound{u}\ {\isacharparenleft}{\kern0pt}\isavar{jSuc}\ \isabound{n}{\isacharparenright}{\kern0pt}\ {\isacharequal}{\kern0pt}\ \isavar{gSuc}\ {\isacharparenleft}{\kern0pt}\isavar{cO}\ \isabound{{\isasymtau}}\ \isabound{u}\ \isabound{n}{\isacharparenright}{\kern0pt}{\isacharparenright}{\kern0pt}\ {\isasymand}\ {\isacharparenleft}{\kern0pt}{\isasymforall}\isabound{{\isasymtau}}\ \isabound{u}\ \isabound{C}\ \isabound{z}\ \isabound{s}\ \isabound{n}{\isachardot}{\kern0pt}\ \isavar{cO}\ \isabound{{\isasymtau}}\ \isabound{u}\ {\isacharparenleft}{\kern0pt}\isavar{jRec}\ \isabound{C}\ \isabound{z}\ \isabound{s}\ \isabound{n}{\isacharparenright}{\kern0pt}\ {\isacharequal}{\kern0pt}\ \isavar{gRec}\ {\isacharparenleft}{\kern0pt}\isavar{cT}\ {\isacharparenleft}{\kern0pt}\isaconst{subf{\isacharunderscore}{\kern0pt}lift}\ {\isadigit{0}}\ {\isacharparenleft}{\kern0pt}\isaconst{Suc}\ {\isadigit{0}}{\isacharparenright}{\kern0pt}\ \isabound{{\isasymtau}}{\isacharparenright}{\kern0pt}\ {\isacharparenleft}{\kern0pt}\isaconst{lift}\ {\isadigit{0}}\ {\isacharparenleft}{\kern0pt}\isaconst{Suc}\ {\isadigit{0}}{\isacharparenright}{\kern0pt}\ \isabound{u}{\isacharparenright}{\kern0pt}\ \isabound{C}{\isacharparenright}{\kern0pt}\ {\isacharparenleft}{\kern0pt}\isavar{cO}\ \isabound{{\isasymtau}}\ \isabound{u}\ \isabound{z}{\isacharparenright}{\kern0pt}\ {\isacharparenleft}{\kern0pt}\isavar{cO}\ {\isacharparenleft}{\kern0pt}\isaconst{subf{\isacharunderscore}{\kern0pt}lift}\ {\isadigit{0}}\ {\isacharparenleft}{\kern0pt}\isaconst{Suc}\ {\isacharparenleft}{\kern0pt}\isaconst{Suc}\ {\isadigit{0}}{\isacharparenright}{\kern0pt}{\isacharparenright}{\kern0pt}\ \isabound{{\isasymtau}}{\isacharparenright}{\kern0pt}\ {\isacharparenleft}{\kern0pt}\isaconst{lift}\ {\isadigit{0}}\ {\isacharparenleft}{\kern0pt}\isaconst{Suc}\ {\isacharparenleft}{\kern0pt}\isaconst{Suc}\ {\isadigit{0}}{\isacharparenright}{\kern0pt}{\isacharparenright}{\kern0pt}\ \isabound{u}{\isacharparenright}{\kern0pt}\ \isabound{s}{\isacharparenright}{\kern0pt}\ {\isacharparenleft}{\kern0pt}\isavar{cO}\ \isabound{{\isasymtau}}\ \isabound{u}\ \isabound{n}{\isacharparenright}{\kern0pt}{\isacharparenright}{\kern0pt}\ {\isasymand}\ {\isacharparenleft}{\kern0pt}{\isasymforall}\isabound{C}{\isachardot}{\kern0pt}\ \isavar{jmSuc}\ \isabound{C}\ {\isacharequal}{\kern0pt}\ \isavar{jsT}\ {\isacharparenleft}{\kern0pt}\isaconst{case{\isacharunderscore}{\kern0pt}nat}\ {\isacharparenleft}{\kern0pt}\isavar{jSuc}\ {\isacharparenleft}{\kern0pt}\isavar{jV}\ {\isacharparenleft}{\kern0pt}\isaconst{Suc}\ {\isadigit{0}}{\isacharparenright}{\kern0pt}{\isacharparenright}{\kern0pt}{\isacharparenright}{\kern0pt}\ {\isacharparenleft}{\kern0pt}{\isasymlambda}\isabound{i}{\isachardot}{\kern0pt}\ \isavar{jV}\ {\isacharparenleft}{\kern0pt}\isaconst{Suc}\ {\isacharparenleft}{\kern0pt}\isaconst{Suc}\ \isabound{i}{\isacharparenright}{\kern0pt}{\isacharparenright}{\kern0pt}{\isacharparenright}{\kern0pt}{\isacharparenright}{\kern0pt}\ \isabound{C}{\isacharparenright}{\kern0pt}}%
}%
\SNIP{Hybrids-Paper-Statements:thm:gml-jpi-def-0}{%
\isakeywordONE{thm}\isamarkupfalse%
\ gml{\isacharunderscore}{\kern0pt}jpi{\isacharunderscore}{\kern0pt}def%
\isanewline%
}%
\SNIP{Hybrids-Paper-Statements:thm:gml-jpi-def-1}{%
\isa{\isaconst{gml{\isacharunderscore}{\kern0pt}jpi}\ \isavar{sS}\ \isavar{sEq}\ \isavar{sMem}\ \isavar{sAll}\ \isavar{W}\ \isavar{HS}\ \isavar{ent}\ \isavar{cT}\ \isavar{cO}\ \isavar{jsT}\ \isavar{jsO}\ \isavar{jV}\ \isavar{jlT}\ \isavar{jlO}\ \isavar{jiT}\ \isavar{jiO}\ \isavar{ji{\isadigit{2}}O}\ \isavar{gU}\ \isavar{gPi}\ \isavar{gLam}\ \isavar{gApp}\ \isavar{jPi}\ \isavar{jLam}\ \isavar{jApp}\ {\isasymequiv}\ \isaconst{gml{\isacharunderscore}{\kern0pt}jsig}\ \isavar{sS}\ \isavar{sEq}\ \isavar{sMem}\ \isavar{sAll}\ \isavar{W}\ \isavar{HS}\ \isavar{ent}\ \isavar{cT}\ \isavar{cO}\ \isavar{jsT}\ \isavar{jsO}\ \isavar{jV}\ \isavar{jlT}\ \isavar{jlO}\ \isavar{jiT}\ \isavar{jiO}\ \isavar{ji{\isadigit{2}}O}\ \isavar{gU}\ {\isasymand}\ \isaconst{gml{\isacharunderscore}{\kern0pt}api}\ \isavar{sS}\ \isavar{sEq}\ \isavar{sMem}\ \isavar{sAll}\ \isavar{W}\ \isavar{HS}\ \isavar{ent}\ \isavar{gPi}\ \isavar{gLam}\ \isavar{gApp}\ {\isasymand}\ \isaconst{gml{\isacharunderscore}{\kern0pt}jpi{\isacharunderscore}{\kern0pt}axioms}\ \isavar{cT}\ \isavar{cO}\ \isavar{gPi}\ \isavar{gLam}\ \isavar{gApp}\ \isavar{jPi}\ \isavar{jLam}\ \isavar{jApp}}%
}%
\SNIP{Hybrids-Paper-Statements:thm:gml-jpi-axioms-def-0}{%
\isakeywordONE{thm}\isamarkupfalse%
\ gml{\isacharunderscore}{\kern0pt}jpi{\isacharunderscore}{\kern0pt}axioms{\isacharunderscore}{\kern0pt}def%
\isanewline%
}%
\SNIP{Hybrids-Paper-Statements:thm:gml-jpi-axioms-def-1}{%
\isa{\isaconst{gml{\isacharunderscore}{\kern0pt}jpi{\isacharunderscore}{\kern0pt}axioms}\ \isavar{cT}\ \isavar{cO}\ \isavar{gPi}\ \isavar{gLam}\ \isavar{gApp}\ \isavar{jPi}\ \isavar{jLam}\ \isavar{jApp}\ {\isasymequiv}\ {\isacharparenleft}{\kern0pt}{\isasymforall}\isabound{{\isasymtau}}\ \isabound{u}\ \isabound{A}\ \isabound{B}{\isachardot}{\kern0pt}\ \isavar{cT}\ \isabound{{\isasymtau}}\ \isabound{u}\ {\isacharparenleft}{\kern0pt}\isavar{jPi}\ \isabound{A}\ \isabound{B}{\isacharparenright}{\kern0pt}\ {\isacharequal}{\kern0pt}\ \isavar{gPi}\ {\isacharparenleft}{\kern0pt}\isavar{cT}\ \isabound{{\isasymtau}}\ \isabound{u}\ \isabound{A}{\isacharparenright}{\kern0pt}\ {\isacharparenleft}{\kern0pt}\isavar{cT}\ {\isacharparenleft}{\kern0pt}\isaconst{subf{\isacharunderscore}{\kern0pt}lift}\ {\isadigit{0}}\ {\isacharparenleft}{\kern0pt}\isaconst{Suc}\ {\isadigit{0}}{\isacharparenright}{\kern0pt}\ \isabound{{\isasymtau}}{\isacharparenright}{\kern0pt}\ {\isacharparenleft}{\kern0pt}\isaconst{lift}\ {\isadigit{0}}\ {\isacharparenleft}{\kern0pt}\isaconst{Suc}\ {\isadigit{0}}{\isacharparenright}{\kern0pt}\ \isabound{u}{\isacharparenright}{\kern0pt}\ \isabound{B}{\isacharparenright}{\kern0pt}{\isacharparenright}{\kern0pt}\ {\isasymand}\ {\isacharparenleft}{\kern0pt}{\isasymforall}\isabound{{\isasymtau}}\ \isabound{u}\ \isabound{A}\ \isabound{b}{\isachardot}{\kern0pt}\ \isavar{cO}\ \isabound{{\isasymtau}}\ \isabound{u}\ {\isacharparenleft}{\kern0pt}\isavar{jLam}\ \isabound{A}\ \isabound{b}{\isacharparenright}{\kern0pt}\ {\isacharequal}{\kern0pt}\ \isavar{gLam}\ {\isacharparenleft}{\kern0pt}\isavar{cT}\ \isabound{{\isasymtau}}\ \isabound{u}\ \isabound{A}{\isacharparenright}{\kern0pt}\ {\isacharparenleft}{\kern0pt}\isavar{cO}\ {\isacharparenleft}{\kern0pt}\isaconst{subf{\isacharunderscore}{\kern0pt}lift}\ {\isadigit{0}}\ {\isacharparenleft}{\kern0pt}\isaconst{Suc}\ {\isadigit{0}}{\isacharparenright}{\kern0pt}\ \isabound{{\isasymtau}}{\isacharparenright}{\kern0pt}\ {\isacharparenleft}{\kern0pt}\isaconst{lift}\ {\isadigit{0}}\ {\isacharparenleft}{\kern0pt}\isaconst{Suc}\ {\isadigit{0}}{\isacharparenright}{\kern0pt}\ \isabound{u}{\isacharparenright}{\kern0pt}\ \isabound{b}{\isacharparenright}{\kern0pt}{\isacharparenright}{\kern0pt}\ {\isasymand}\ {\isacharparenleft}{\kern0pt}{\isasymforall}\isabound{{\isasymtau}}\ \isabound{u}\ \isabound{f}\ \isabound{a}{\isachardot}{\kern0pt}\ \isavar{cO}\ \isabound{{\isasymtau}}\ \isabound{u}\ {\isacharparenleft}{\kern0pt}\isavar{jApp}\ \isabound{f}\ \isabound{a}{\isacharparenright}{\kern0pt}\ {\isacharequal}{\kern0pt}\ \isavar{gApp}\ {\isacharparenleft}{\kern0pt}\isavar{cO}\ \isabound{{\isasymtau}}\ \isabound{u}\ \isabound{f}{\isacharparenright}{\kern0pt}\ {\isacharparenleft}{\kern0pt}\isavar{cO}\ \isabound{{\isasymtau}}\ \isabound{u}\ \isabound{a}{\isacharparenright}{\kern0pt}{\isacharparenright}{\kern0pt}}%
}%
\SNIP{Hybrids-Paper-Statements:thm:gml-jpl-def-0}{%
\isakeywordONE{thm}\isamarkupfalse%
\ gml{\isacharunderscore}{\kern0pt}jpl{\isacharunderscore}{\kern0pt}def%
\isanewline%
}%
\SNIP{Hybrids-Paper-Statements:thm:gml-jpl-def-1}{%
\isa{\isaconst{gml{\isacharunderscore}{\kern0pt}jpl}\ \isavar{sS}\ \isavar{sEq}\ \isavar{sMem}\ \isavar{sAll}\ \isavar{W}\ \isavar{HS}\ \isavar{ent}\ \isavar{cT}\ \isavar{cO}\ \isavar{jsT}\ \isavar{jsO}\ \isavar{jV}\ \isavar{jlT}\ \isavar{jlO}\ \isavar{jiT}\ \isavar{jiO}\ \isavar{ji{\isadigit{2}}O}\ \isavar{gU}\ \isavar{gPlus}\ \isavar{gInl}\ \isavar{gInr}\ \isavar{gCase}\ \isavar{jPlus}\ \isavar{jInl}\ \isavar{jInr}\ \isavar{jCase}\ \isavar{jmInl}\ \isavar{jmInr}\ {\isasymequiv}\ \isaconst{gml{\isacharunderscore}{\kern0pt}jsig}\ \isavar{sS}\ \isavar{sEq}\ \isavar{sMem}\ \isavar{sAll}\ \isavar{W}\ \isavar{HS}\ \isavar{ent}\ \isavar{cT}\ \isavar{cO}\ \isavar{jsT}\ \isavar{jsO}\ \isavar{jV}\ \isavar{jlT}\ \isavar{jlO}\ \isavar{jiT}\ \isavar{jiO}\ \isavar{ji{\isadigit{2}}O}\ \isavar{gU}\ {\isasymand}\ \isaconst{gml{\isacharunderscore}{\kern0pt}apl}\ \isavar{sS}\ \isavar{sEq}\ \isavar{sMem}\ \isavar{sAll}\ \isavar{W}\ \isavar{HS}\ \isavar{ent}\ \isavar{gPlus}\ \isavar{gInl}\ \isavar{gInr}\ \isavar{gCase}\ {\isasymand}\ \isaconst{gml{\isacharunderscore}{\kern0pt}jpl{\isacharunderscore}{\kern0pt}axioms}\ \isavar{cT}\ \isavar{cO}\ \isavar{jsT}\ \isavar{jV}\ \isavar{gPlus}\ \isavar{gInl}\ \isavar{gInr}\ \isavar{gCase}\ \isavar{jPlus}\ \isavar{jInl}\ \isavar{jInr}\ \isavar{jCase}\ \isavar{jmInl}\ \isavar{jmInr}}%
}%
\SNIP{Hybrids-Paper-Statements:thm:gml-jpl-axioms-def-0}{%
\isakeywordONE{thm}\isamarkupfalse%
\ gml{\isacharunderscore}{\kern0pt}jpl{\isacharunderscore}{\kern0pt}axioms{\isacharunderscore}{\kern0pt}def%
\isanewline%
}%
\SNIP{Hybrids-Paper-Statements:thm:gml-jpl-axioms-def-1}{%
\isa{\isaconst{gml{\isacharunderscore}{\kern0pt}jpl{\isacharunderscore}{\kern0pt}axioms}\ \isavar{cT}\ \isavar{cO}\ \isavar{jsT}\ \isavar{jV}\ \isavar{gPlus}\ \isavar{gInl}\ \isavar{gInr}\ \isavar{gCase}\ \isavar{jPlus}\ \isavar{jInl}\ \isavar{jInr}\ \isavar{jCase}\ \isavar{jmInl}\ \isavar{jmInr}\ {\isasymequiv}\ {\isacharparenleft}{\kern0pt}{\isacharparenleft}{\kern0pt}{\isasymforall}\isabound{{\isasymtau}}\ \isabound{u}\ \isabound{A}\ \isabound{B}{\isachardot}{\kern0pt}\ \isavar{cT}\ \isabound{{\isasymtau}}\ \isabound{u}\ {\isacharparenleft}{\kern0pt}\isavar{jPlus}\ \isabound{A}\ \isabound{B}{\isacharparenright}{\kern0pt}\ {\isacharequal}{\kern0pt}\ \isavar{gPlus}\ {\isacharparenleft}{\kern0pt}\isavar{cT}\ \isabound{{\isasymtau}}\ \isabound{u}\ \isabound{A}{\isacharparenright}{\kern0pt}\ {\isacharparenleft}{\kern0pt}\isavar{cT}\ \isabound{{\isasymtau}}\ \isabound{u}\ \isabound{B}{\isacharparenright}{\kern0pt}{\isacharparenright}{\kern0pt}\ {\isasymand}\ {\isacharparenleft}{\kern0pt}{\isasymforall}\isabound{{\isasymtau}}\ \isabound{u}\ \isabound{a}{\isachardot}{\kern0pt}\ \isavar{cO}\ \isabound{{\isasymtau}}\ \isabound{u}\ {\isacharparenleft}{\kern0pt}\isavar{jInl}\ \isabound{a}{\isacharparenright}{\kern0pt}\ {\isacharequal}{\kern0pt}\ \isavar{gInl}\ {\isacharparenleft}{\kern0pt}\isavar{cO}\ \isabound{{\isasymtau}}\ \isabound{u}\ \isabound{a}{\isacharparenright}{\kern0pt}{\isacharparenright}{\kern0pt}\ {\isasymand}\ {\isacharparenleft}{\kern0pt}{\isasymforall}\isabound{{\isasymtau}}\ \isabound{u}\ \isabound{a}{\isachardot}{\kern0pt}\ \isavar{cO}\ \isabound{{\isasymtau}}\ \isabound{u}\ {\isacharparenleft}{\kern0pt}\isavar{jInr}\ \isabound{a}{\isacharparenright}{\kern0pt}\ {\isacharequal}{\kern0pt}\ \isavar{gInr}\ {\isacharparenleft}{\kern0pt}\isavar{cO}\ \isabound{{\isasymtau}}\ \isabound{u}\ \isabound{a}{\isacharparenright}{\kern0pt}{\isacharparenright}{\kern0pt}{\isacharparenright}{\kern0pt}\ {\isasymand}\ {\isacharparenleft}{\kern0pt}{\isasymforall}\isabound{{\isasymtau}}\ \isabound{u}\ \isabound{C}\ \isabound{d}\ \isabound{e}\ \isabound{c}{\isachardot}{\kern0pt}\ \isavar{cO}\ \isabound{{\isasymtau}}\ \isabound{u}\ {\isacharparenleft}{\kern0pt}\isavar{jCase}\ \isabound{C}\ \isabound{d}\ \isabound{e}\ \isabound{c}{\isacharparenright}{\kern0pt}\ {\isacharequal}{\kern0pt}\ \isavar{gCase}\ {\isacharparenleft}{\kern0pt}\isavar{cT}\ {\isacharparenleft}{\kern0pt}\isaconst{subf{\isacharunderscore}{\kern0pt}lift}\ {\isadigit{0}}\ {\isacharparenleft}{\kern0pt}\isaconst{Suc}\ {\isadigit{0}}{\isacharparenright}{\kern0pt}\ \isabound{{\isasymtau}}{\isacharparenright}{\kern0pt}\ {\isacharparenleft}{\kern0pt}\isaconst{lift}\ {\isadigit{0}}\ {\isacharparenleft}{\kern0pt}\isaconst{Suc}\ {\isadigit{0}}{\isacharparenright}{\kern0pt}\ \isabound{u}{\isacharparenright}{\kern0pt}\ \isabound{C}{\isacharparenright}{\kern0pt}\ {\isacharparenleft}{\kern0pt}\isavar{cO}\ {\isacharparenleft}{\kern0pt}\isaconst{subf{\isacharunderscore}{\kern0pt}lift}\ {\isadigit{0}}\ {\isacharparenleft}{\kern0pt}\isaconst{Suc}\ {\isadigit{0}}{\isacharparenright}{\kern0pt}\ \isabound{{\isasymtau}}{\isacharparenright}{\kern0pt}\ {\isacharparenleft}{\kern0pt}\isaconst{lift}\ {\isadigit{0}}\ {\isacharparenleft}{\kern0pt}\isaconst{Suc}\ {\isadigit{0}}{\isacharparenright}{\kern0pt}\ \isabound{u}{\isacharparenright}{\kern0pt}\ \isabound{d}{\isacharparenright}{\kern0pt}\ {\isacharparenleft}{\kern0pt}\isavar{cO}\ {\isacharparenleft}{\kern0pt}\isaconst{subf{\isacharunderscore}{\kern0pt}lift}\ {\isadigit{0}}\ {\isacharparenleft}{\kern0pt}\isaconst{Suc}\ {\isadigit{0}}{\isacharparenright}{\kern0pt}\ \isabound{{\isasymtau}}{\isacharparenright}{\kern0pt}\ {\isacharparenleft}{\kern0pt}\isaconst{lift}\ {\isadigit{0}}\ {\isacharparenleft}{\kern0pt}\isaconst{Suc}\ {\isadigit{0}}{\isacharparenright}{\kern0pt}\ \isabound{u}{\isacharparenright}{\kern0pt}\ \isabound{e}{\isacharparenright}{\kern0pt}\ {\isacharparenleft}{\kern0pt}\isavar{cO}\ \isabound{{\isasymtau}}\ \isabound{u}\ \isabound{c}{\isacharparenright}{\kern0pt}{\isacharparenright}{\kern0pt}\ {\isasymand}\ {\isacharparenleft}{\kern0pt}{\isasymforall}\isabound{C}{\isachardot}{\kern0pt}\ \isavar{jmInl}\ \isabound{C}\ {\isacharequal}{\kern0pt}\ \isavar{jsT}\ {\isacharparenleft}{\kern0pt}\isaconst{case{\isacharunderscore}{\kern0pt}nat}\ {\isacharparenleft}{\kern0pt}\isavar{jInl}\ {\isacharparenleft}{\kern0pt}\isavar{jV}\ {\isadigit{0}}{\isacharparenright}{\kern0pt}{\isacharparenright}{\kern0pt}\ {\isacharparenleft}{\kern0pt}{\isasymlambda}\isabound{i}{\isachardot}{\kern0pt}\ \isavar{jV}\ {\isacharparenleft}{\kern0pt}\isaconst{Suc}\ \isabound{i}{\isacharparenright}{\kern0pt}{\isacharparenright}{\kern0pt}{\isacharparenright}{\kern0pt}\ \isabound{C}{\isacharparenright}{\kern0pt}\ {\isasymand}\ {\isacharparenleft}{\kern0pt}{\isasymforall}\isabound{C}{\isachardot}{\kern0pt}\ \isavar{jmInr}\ \isabound{C}\ {\isacharequal}{\kern0pt}\ \isavar{jsT}\ {\isacharparenleft}{\kern0pt}\isaconst{case{\isacharunderscore}{\kern0pt}nat}\ {\isacharparenleft}{\kern0pt}\isavar{jInr}\ {\isacharparenleft}{\kern0pt}\isavar{jV}\ {\isadigit{0}}{\isacharparenright}{\kern0pt}{\isacharparenright}{\kern0pt}\ {\isacharparenleft}{\kern0pt}{\isasymlambda}\isabound{i}{\isachardot}{\kern0pt}\ \isavar{jV}\ {\isacharparenleft}{\kern0pt}\isaconst{Suc}\ \isabound{i}{\isacharparenright}{\kern0pt}{\isacharparenright}{\kern0pt}{\isacharparenright}{\kern0pt}\ \isabound{C}{\isacharparenright}{\kern0pt}}%
}%
\SNIP{Hybrids-Paper-Statements:thm:gml-jsg-def-0}{%
\isakeywordONE{thm}\isamarkupfalse%
\ gml{\isacharunderscore}{\kern0pt}jsg{\isacharunderscore}{\kern0pt}def%
\isanewline%
}%
\SNIP{Hybrids-Paper-Statements:thm:gml-jsg-def-1}{%
\isa{\isaconst{gml{\isacharunderscore}{\kern0pt}jsg}\ \isavar{sS}\ \isavar{sEq}\ \isavar{sMem}\ \isavar{sAll}\ \isavar{W}\ \isavar{HS}\ \isavar{ent}\ \isavar{cT}\ \isavar{cO}\ \isavar{jsT}\ \isavar{jsO}\ \isavar{jV}\ \isavar{jlT}\ \isavar{jlO}\ \isavar{jiT}\ \isavar{jiO}\ \isavar{ji{\isadigit{2}}O}\ \isavar{gU}\ \isavar{gSig}\ \isavar{gPair}\ \isavar{gSpl}\ \isavar{jSig}\ \isavar{jPair}\ \isavar{jSpl}\ \isavar{jmPair}\ {\isasymequiv}\ \isaconst{gml{\isacharunderscore}{\kern0pt}jsig}\ \isavar{sS}\ \isavar{sEq}\ \isavar{sMem}\ \isavar{sAll}\ \isavar{W}\ \isavar{HS}\ \isavar{ent}\ \isavar{cT}\ \isavar{cO}\ \isavar{jsT}\ \isavar{jsO}\ \isavar{jV}\ \isavar{jlT}\ \isavar{jlO}\ \isavar{jiT}\ \isavar{jiO}\ \isavar{ji{\isadigit{2}}O}\ \isavar{gU}\ {\isasymand}\ \isaconst{gml{\isacharunderscore}{\kern0pt}asg}\ \isavar{sS}\ \isavar{sEq}\ \isavar{sMem}\ \isavar{sAll}\ \isavar{W}\ \isavar{HS}\ \isavar{ent}\ \isavar{gSig}\ \isavar{gPair}\ \isavar{gSpl}\ {\isasymand}\ \isaconst{gml{\isacharunderscore}{\kern0pt}jsg{\isacharunderscore}{\kern0pt}axioms}\ \isavar{cT}\ \isavar{cO}\ \isavar{jsT}\ \isavar{jV}\ \isavar{gSig}\ \isavar{gPair}\ \isavar{gSpl}\ \isavar{jSig}\ \isavar{jPair}\ \isavar{jSpl}\ \isavar{jmPair}}%
}%
\SNIP{Hybrids-Paper-Statements:thm:gml-jsg-axioms-def-0}{%
\isakeywordONE{thm}\isamarkupfalse%
\ gml{\isacharunderscore}{\kern0pt}jsg{\isacharunderscore}{\kern0pt}axioms{\isacharunderscore}{\kern0pt}def%
\isanewline%
}%
\SNIP{Hybrids-Paper-Statements:thm:gml-jsg-axioms-def-1}{%
\isa{\isaconst{gml{\isacharunderscore}{\kern0pt}jsg{\isacharunderscore}{\kern0pt}axioms}\ \isavar{cT}\ \isavar{cO}\ \isavar{jsT}\ \isavar{jV}\ \isavar{gSig}\ \isavar{gPair}\ \isavar{gSpl}\ \isavar{jSig}\ \isavar{jPair}\ \isavar{jSpl}\ \isavar{jmPair}\ {\isasymequiv}\ {\isacharparenleft}{\kern0pt}{\isacharparenleft}{\kern0pt}{\isasymforall}\isabound{{\isasymtau}}\ \isabound{u}\ \isabound{A}\ \isabound{B}{\isachardot}{\kern0pt}\ \isavar{cT}\ \isabound{{\isasymtau}}\ \isabound{u}\ {\isacharparenleft}{\kern0pt}\isavar{jSig}\ \isabound{A}\ \isabound{B}{\isacharparenright}{\kern0pt}\ {\isacharequal}{\kern0pt}\ \isavar{gSig}\ {\isacharparenleft}{\kern0pt}\isavar{cT}\ \isabound{{\isasymtau}}\ \isabound{u}\ \isabound{A}{\isacharparenright}{\kern0pt}\ {\isacharparenleft}{\kern0pt}\isavar{cT}\ {\isacharparenleft}{\kern0pt}\isaconst{subf{\isacharunderscore}{\kern0pt}lift}\ {\isadigit{0}}\ {\isacharparenleft}{\kern0pt}\isaconst{Suc}\ {\isadigit{0}}{\isacharparenright}{\kern0pt}\ \isabound{{\isasymtau}}{\isacharparenright}{\kern0pt}\ {\isacharparenleft}{\kern0pt}\isaconst{lift}\ {\isadigit{0}}\ {\isacharparenleft}{\kern0pt}\isaconst{Suc}\ {\isadigit{0}}{\isacharparenright}{\kern0pt}\ \isabound{u}{\isacharparenright}{\kern0pt}\ \isabound{B}{\isacharparenright}{\kern0pt}{\isacharparenright}{\kern0pt}\ {\isasymand}\ {\isacharparenleft}{\kern0pt}{\isasymforall}\isabound{{\isasymtau}}\ \isabound{u}\ \isabound{a}\ \isabound{b}{\isachardot}{\kern0pt}\ \isavar{cO}\ \isabound{{\isasymtau}}\ \isabound{u}\ {\isacharparenleft}{\kern0pt}\isavar{jPair}\ \isabound{a}\ \isabound{b}{\isacharparenright}{\kern0pt}\ {\isacharequal}{\kern0pt}\ \isavar{gPair}\ {\isacharparenleft}{\kern0pt}\isavar{cO}\ \isabound{{\isasymtau}}\ \isabound{u}\ \isabound{a}{\isacharparenright}{\kern0pt}\ {\isacharparenleft}{\kern0pt}\isavar{cO}\ \isabound{{\isasymtau}}\ \isabound{u}\ \isabound{b}{\isacharparenright}{\kern0pt}{\isacharparenright}{\kern0pt}{\isacharparenright}{\kern0pt}\ {\isasymand}\ {\isacharparenleft}{\kern0pt}{\isasymforall}\isabound{{\isasymtau}}\ \isabound{u}\ \isabound{C}\ \isabound{d}\ \isabound{c}{\isachardot}{\kern0pt}\ \isavar{cO}\ \isabound{{\isasymtau}}\ \isabound{u}\ {\isacharparenleft}{\kern0pt}\isavar{jSpl}\ \isabound{C}\ \isabound{d}\ \isabound{c}{\isacharparenright}{\kern0pt}\ {\isacharequal}{\kern0pt}\ \isavar{gSpl}\ {\isacharparenleft}{\kern0pt}\isavar{cT}\ {\isacharparenleft}{\kern0pt}\isaconst{subf{\isacharunderscore}{\kern0pt}lift}\ {\isadigit{0}}\ {\isacharparenleft}{\kern0pt}\isaconst{Suc}\ {\isadigit{0}}{\isacharparenright}{\kern0pt}\ \isabound{{\isasymtau}}{\isacharparenright}{\kern0pt}\ {\isacharparenleft}{\kern0pt}\isaconst{lift}\ {\isadigit{0}}\ {\isacharparenleft}{\kern0pt}\isaconst{Suc}\ {\isadigit{0}}{\isacharparenright}{\kern0pt}\ \isabound{u}{\isacharparenright}{\kern0pt}\ \isabound{C}{\isacharparenright}{\kern0pt}\ {\isacharparenleft}{\kern0pt}\isavar{cO}\ {\isacharparenleft}{\kern0pt}\isaconst{subf{\isacharunderscore}{\kern0pt}lift}\ {\isadigit{0}}\ {\isacharparenleft}{\kern0pt}\isaconst{Suc}\ {\isacharparenleft}{\kern0pt}\isaconst{Suc}\ {\isadigit{0}}{\isacharparenright}{\kern0pt}{\isacharparenright}{\kern0pt}\ \isabound{{\isasymtau}}{\isacharparenright}{\kern0pt}\ {\isacharparenleft}{\kern0pt}\isaconst{lift}\ {\isadigit{0}}\ {\isacharparenleft}{\kern0pt}\isaconst{Suc}\ {\isacharparenleft}{\kern0pt}\isaconst{Suc}\ {\isadigit{0}}{\isacharparenright}{\kern0pt}{\isacharparenright}{\kern0pt}\ \isabound{u}{\isacharparenright}{\kern0pt}\ \isabound{d}{\isacharparenright}{\kern0pt}\ {\isacharparenleft}{\kern0pt}\isavar{cO}\ \isabound{{\isasymtau}}\ \isabound{u}\ \isabound{c}{\isacharparenright}{\kern0pt}{\isacharparenright}{\kern0pt}\ {\isasymand}\ {\isacharparenleft}{\kern0pt}{\isasymforall}\isabound{C}{\isachardot}{\kern0pt}\ \isavar{jmPair}\ \isabound{C}\ {\isacharequal}{\kern0pt}\ \isavar{jsT}\ {\isacharparenleft}{\kern0pt}\isaconst{case{\isacharunderscore}{\kern0pt}nat}\ {\isacharparenleft}{\kern0pt}\isavar{jPair}\ {\isacharparenleft}{\kern0pt}\isavar{jV}\ {\isacharparenleft}{\kern0pt}\isaconst{Suc}\ {\isadigit{0}}{\isacharparenright}{\kern0pt}{\isacharparenright}{\kern0pt}\ {\isacharparenleft}{\kern0pt}\isavar{jV}\ {\isadigit{0}}{\isacharparenright}{\kern0pt}{\isacharparenright}{\kern0pt}\ {\isacharparenleft}{\kern0pt}{\isasymlambda}\isabound{i}{\isachardot}{\kern0pt}\ \isavar{jV}\ {\isacharparenleft}{\kern0pt}\isaconst{Suc}\ {\isacharparenleft}{\kern0pt}\isaconst{Suc}\ \isabound{i}{\isacharparenright}{\kern0pt}{\isacharparenright}{\kern0pt}{\isacharparenright}{\kern0pt}{\isacharparenright}{\kern0pt}\ \isabound{C}{\isacharparenright}{\kern0pt}}%
}%
\SNIP{Hybrids-Paper-Statements:thm:gml-rulesG-def-0}{%
\isakeywordONE{thm}\isamarkupfalse%
\ gml{\isacharunderscore}{\kern0pt}rulesG{\isacharunderscore}{\kern0pt}def%
\isanewline%
}%
\SNIP{Hybrids-Paper-Statements:thm:gml-rulesG-def-1}{%
\isa{\isaconst{gml{\isacharunderscore}{\kern0pt}rulesG}\ \isavar{g}\ \isavar{Ty}\ \isavar{TyEq}\ \isavar{El}\ \isavar{ElEq}\ \isavar{Mor}\ {\isasymequiv}\ \isaconst{gml{\isacharunderscore}{\kern0pt}rulesG{\isacharunderscore}{\kern0pt}fin}\ \isavar{g}\ \isavar{Ty}\ \isavar{TyEq}\ \isavar{El}\ \isavar{ElEq}\ \isavar{Mor}\ {\isasymand}\ \isaconst{gml{\isacharunderscore}{\kern0pt}rulesG{\isacharunderscore}{\kern0pt}axioms}\ \isavar{Ty}\ \isavar{TyEq}\ \isavar{El}\ \isavar{ElEq}}%
}%
\SNIP{Hybrids-Paper-Statements:thm:gml-rulesG-axioms-def-0}{%
\isakeywordONE{thm}\isamarkupfalse%
\ gml{\isacharunderscore}{\kern0pt}rulesG{\isacharunderscore}{\kern0pt}axioms{\isacharunderscore}{\kern0pt}def%
\isanewline%
}%
\SNIP{Hybrids-Paper-Statements:thm:gml-rulesG-axioms-def-1}{%
\isa{\isaconst{gml{\isacharunderscore}{\kern0pt}rulesG{\isacharunderscore}{\kern0pt}axioms}\ \isavar{Ty}\ \isavar{TyEq}\ \isavar{El}\ \isavar{ElEq}\ {\isasymequiv}\ {\isacharparenleft}{\kern0pt}{\isacharparenleft}{\kern0pt}{\isacharparenleft}{\kern0pt}{\isasymforall}\isabound{{\isasymGamma}}{\isachardot}{\kern0pt}\ \isavar{Ty}\ \isabound{{\isasymGamma}}\ \isaconst{gmlNat}{\isacharparenright}{\kern0pt}\ {\isasymand}\ {\isacharparenleft}{\kern0pt}{\isasymforall}\isabound{{\isasymGamma}}{\isachardot}{\kern0pt}\ \isavar{El}\ \isabound{{\isasymGamma}}\ \isaconst{gmlZero}\ \isaconst{gmlNat}{\isacharparenright}{\kern0pt}{\isacharparenright}{\kern0pt}\ {\isasymand}\ {\isacharparenleft}{\kern0pt}{\isasymforall}\isabound{{\isasymGamma}}\ \isabound{n}{\isachardot}{\kern0pt}\ \isavar{El}\ \isabound{{\isasymGamma}}\ \isabound{n}\ \isaconst{gmlNat}\ {\isasymlongrightarrow}\ \isavar{El}\ \isabound{{\isasymGamma}}\ {\isacharparenleft}{\kern0pt}\isaconst{gmlSuc}\ \isabound{n}{\isacharparenright}{\kern0pt}\ \isaconst{gmlNat}{\isacharparenright}{\kern0pt}\ {\isasymand}\ {\isacharparenleft}{\kern0pt}{\isasymforall}\isabound{{\isasymGamma}}\ \isabound{n}\ \isabound{n{\isacharprime}{\kern0pt}}{\isachardot}{\kern0pt}\ \isavar{ElEq}\ \isabound{{\isasymGamma}}\ \isabound{n}\ \isabound{n{\isacharprime}{\kern0pt}}\ \isaconst{gmlNat}\ {\isasymlongrightarrow}\ \isavar{ElEq}\ \isabound{{\isasymGamma}}\ {\isacharparenleft}{\kern0pt}\isaconst{gmlSuc}\ \isabound{n}{\isacharparenright}{\kern0pt}\ {\isacharparenleft}{\kern0pt}\isaconst{gmlSuc}\ \isabound{n{\isacharprime}{\kern0pt}}{\isacharparenright}{\kern0pt}\ \isaconst{gmlNat}{\isacharparenright}{\kern0pt}{\isacharparenright}{\kern0pt}\ {\isasymand}\ {\isacharparenleft}{\kern0pt}{\isacharparenleft}{\kern0pt}{\isasymforall}\isabound{{\isasymGamma}}\ \isabound{C}\ \isabound{z}\ \isabound{s}\ \isabound{n}{\isachardot}{\kern0pt}\ \isavar{Ty}\ {\isacharparenleft}{\kern0pt}\isaconst{gmlNat}\ {\isacharhash}{\kern0pt}\ \isabound{{\isasymGamma}}{\isacharparenright}{\kern0pt}\ \isabound{C}\ {\isasymlongrightarrow}\ \isavar{El}\ \isabound{{\isasymGamma}}\ \isabound{z}\ {\isacharparenleft}{\kern0pt}\isaconst{gml{\isacharunderscore}{\kern0pt}instT}\ \isaconst{gmlZero}\ \isabound{C}{\isacharparenright}{\kern0pt}\ {\isasymlongrightarrow}\ \isavar{El}\ {\isacharparenleft}{\kern0pt}\isabound{C}\ {\isacharhash}{\kern0pt}\ \isaconst{gmlNat}\ {\isacharhash}{\kern0pt}\ \isabound{{\isasymGamma}}{\isacharparenright}{\kern0pt}\ \isabound{s}\ {\isacharparenleft}{\kern0pt}\isaconst{gml{\isacharunderscore}{\kern0pt}mSuc}\ \isabound{C}{\isacharparenright}{\kern0pt}\ {\isasymlongrightarrow}\ \isavar{El}\ \isabound{{\isasymGamma}}\ \isabound{n}\ \isaconst{gmlNat}\ {\isasymlongrightarrow}\ \isavar{El}\ \isabound{{\isasymGamma}}\ {\isacharparenleft}{\kern0pt}\isaconst{gmlRec}\ \isabound{C}\ \isabound{z}\ \isabound{s}\ \isabound{n}{\isacharparenright}{\kern0pt}\ {\isacharparenleft}{\kern0pt}\isaconst{gml{\isacharunderscore}{\kern0pt}instT}\ \isabound{n}\ \isabound{C}{\isacharparenright}{\kern0pt}{\isacharparenright}{\kern0pt}\ {\isasymand}\ {\isacharparenleft}{\kern0pt}{\isasymforall}\isabound{{\isasymGamma}}\ \isabound{C}\ \isabound{C{\isacharprime}{\kern0pt}}\ \isabound{z}\ \isabound{z{\isacharprime}{\kern0pt}}\ \isabound{s}\ \isabound{s{\isacharprime}{\kern0pt}}\ \isabound{n}\ \isabound{n{\isacharprime}{\kern0pt}}{\isachardot}{\kern0pt}\ \isavar{Ty}\ {\isacharparenleft}{\kern0pt}\isaconst{gmlNat}\ {\isacharhash}{\kern0pt}\ \isabound{{\isasymGamma}}{\isacharparenright}{\kern0pt}\ \isabound{C}\ {\isasymlongrightarrow}\ \isavar{TyEq}\ {\isacharparenleft}{\kern0pt}\isaconst{gmlNat}\ {\isacharhash}{\kern0pt}\ \isabound{{\isasymGamma}}{\isacharparenright}{\kern0pt}\ \isabound{C}\ \isabound{C{\isacharprime}{\kern0pt}}\ {\isasymlongrightarrow}\ \isavar{ElEq}\ \isabound{{\isasymGamma}}\ \isabound{z}\ \isabound{z{\isacharprime}{\kern0pt}}\ {\isacharparenleft}{\kern0pt}\isaconst{gml{\isacharunderscore}{\kern0pt}instT}\ \isaconst{gmlZero}\ \isabound{C}{\isacharparenright}{\kern0pt}\ {\isasymlongrightarrow}\ \isavar{ElEq}\ {\isacharparenleft}{\kern0pt}\isabound{C}\ {\isacharhash}{\kern0pt}\ \isaconst{gmlNat}\ {\isacharhash}{\kern0pt}\ \isabound{{\isasymGamma}}{\isacharparenright}{\kern0pt}\ \isabound{s}\ \isabound{s{\isacharprime}{\kern0pt}}\ {\isacharparenleft}{\kern0pt}\isaconst{gml{\isacharunderscore}{\kern0pt}mSuc}\ \isabound{C}{\isacharparenright}{\kern0pt}\ {\isasymlongrightarrow}\ \isavar{ElEq}\ \isabound{{\isasymGamma}}\ \isabound{n}\ \isabound{n{\isacharprime}{\kern0pt}}\ \isaconst{gmlNat}\ {\isasymlongrightarrow}\ \isavar{ElEq}\ \isabound{{\isasymGamma}}\ {\isacharparenleft}{\kern0pt}\isaconst{gmlRec}\ \isabound{C}\ \isabound{z}\ \isabound{s}\ \isabound{n}{\isacharparenright}{\kern0pt}\ {\isacharparenleft}{\kern0pt}\isaconst{gmlRec}\ \isabound{C{\isacharprime}{\kern0pt}}\ \isabound{z{\isacharprime}{\kern0pt}}\ \isabound{s{\isacharprime}{\kern0pt}}\ \isabound{n{\isacharprime}{\kern0pt}}{\isacharparenright}{\kern0pt}\ {\isacharparenleft}{\kern0pt}\isaconst{gml{\isacharunderscore}{\kern0pt}instT}\ \isabound{n}\ \isabound{C}{\isacharparenright}{\kern0pt}{\isacharparenright}{\kern0pt}{\isacharparenright}{\kern0pt}\ {\isasymand}\ {\isacharparenleft}{\kern0pt}{\isasymforall}\isabound{{\isasymGamma}}\ \isabound{C}\ \isabound{z}\ \isabound{s}{\isachardot}{\kern0pt}\ \isavar{Ty}\ {\isacharparenleft}{\kern0pt}\isaconst{gmlNat}\ {\isacharhash}{\kern0pt}\ \isabound{{\isasymGamma}}{\isacharparenright}{\kern0pt}\ \isabound{C}\ {\isasymlongrightarrow}\ \isavar{El}\ \isabound{{\isasymGamma}}\ \isabound{z}\ {\isacharparenleft}{\kern0pt}\isaconst{gml{\isacharunderscore}{\kern0pt}instT}\ \isaconst{gmlZero}\ \isabound{C}{\isacharparenright}{\kern0pt}\ {\isasymlongrightarrow}\ \isavar{El}\ {\isacharparenleft}{\kern0pt}\isabound{C}\ {\isacharhash}{\kern0pt}\ \isaconst{gmlNat}\ {\isacharhash}{\kern0pt}\ \isabound{{\isasymGamma}}{\isacharparenright}{\kern0pt}\ \isabound{s}\ {\isacharparenleft}{\kern0pt}\isaconst{gml{\isacharunderscore}{\kern0pt}mSuc}\ \isabound{C}{\isacharparenright}{\kern0pt}\ {\isasymlongrightarrow}\ \isavar{ElEq}\ \isabound{{\isasymGamma}}\ {\isacharparenleft}{\kern0pt}\isaconst{gmlRec}\ \isabound{C}\ \isabound{z}\ \isabound{s}\ \isaconst{gmlZero}{\isacharparenright}{\kern0pt}\ \isabound{z}\ {\isacharparenleft}{\kern0pt}\isaconst{gml{\isacharunderscore}{\kern0pt}instT}\ \isaconst{gmlZero}\ \isabound{C}{\isacharparenright}{\kern0pt}{\isacharparenright}{\kern0pt}\ {\isasymand}\ {\isacharparenleft}{\kern0pt}{\isasymforall}\isabound{{\isasymGamma}}\ \isabound{C}\ \isabound{z}\ \isabound{s}\ \isabound{n}{\isachardot}{\kern0pt}\ \isavar{Ty}\ {\isacharparenleft}{\kern0pt}\isaconst{gmlNat}\ {\isacharhash}{\kern0pt}\ \isabound{{\isasymGamma}}{\isacharparenright}{\kern0pt}\ \isabound{C}\ {\isasymlongrightarrow}\ \isavar{El}\ \isabound{{\isasymGamma}}\ \isabound{z}\ {\isacharparenleft}{\kern0pt}\isaconst{gml{\isacharunderscore}{\kern0pt}instT}\ \isaconst{gmlZero}\ \isabound{C}{\isacharparenright}{\kern0pt}\ {\isasymlongrightarrow}\ \isavar{El}\ {\isacharparenleft}{\kern0pt}\isabound{C}\ {\isacharhash}{\kern0pt}\ \isaconst{gmlNat}\ {\isacharhash}{\kern0pt}\ \isabound{{\isasymGamma}}{\isacharparenright}{\kern0pt}\ \isabound{s}\ {\isacharparenleft}{\kern0pt}\isaconst{gml{\isacharunderscore}{\kern0pt}mSuc}\ \isabound{C}{\isacharparenright}{\kern0pt}\ {\isasymlongrightarrow}\ \isavar{El}\ \isabound{{\isasymGamma}}\ \isabound{n}\ \isaconst{gmlNat}\ {\isasymlongrightarrow}\ \isavar{ElEq}\ \isabound{{\isasymGamma}}\ {\isacharparenleft}{\kern0pt}\isaconst{gmlRec}\ \isabound{C}\ \isabound{z}\ \isabound{s}\ {\isacharparenleft}{\kern0pt}\isaconst{gmlSuc}\ \isabound{n}{\isacharparenright}{\kern0pt}{\isacharparenright}{\kern0pt}\ {\isacharparenleft}{\kern0pt}\isaconst{gml{\isacharunderscore}{\kern0pt}inst{\isadigit{2}}O}\ \isabound{n}\ {\isacharparenleft}{\kern0pt}\isaconst{gmlRec}\ \isabound{C}\ \isabound{z}\ \isabound{s}\ \isabound{n}{\isacharparenright}{\kern0pt}\ \isabound{s}{\isacharparenright}{\kern0pt}\ {\isacharparenleft}{\kern0pt}\isaconst{gml{\isacharunderscore}{\kern0pt}instT}\ {\isacharparenleft}{\kern0pt}\isaconst{gmlSuc}\ \isabound{n}{\isacharparenright}{\kern0pt}\ \isabound{C}{\isacharparenright}{\kern0pt}{\isacharparenright}{\kern0pt}}%
}%
\SNIP{Hybrids-Paper-Statements:thm:gml-ufsig-def-0}{%
\isakeywordONE{thm}\isamarkupfalse%
\ gml{\isacharunderscore}{\kern0pt}ufsig{\isacharunderscore}{\kern0pt}def%
\isanewline%
}%
\SNIP{Hybrids-Paper-Statements:thm:gml-ufsig-def-1}{%
\isa{\isaconst{gml{\isacharunderscore}{\kern0pt}ufsig}\ \isavar{sS}\ \isavar{sEq}\ \isavar{sMem}\ \isavar{sAll}\ \isavar{W}\ \isavar{HS}\ \isavar{ent}\ \isavar{gPi}\ \isavar{gSig}\ \isavar{gPlus}\ \isavar{gId}\ \isavar{gFin}\ \isavar{gNat}\ \isavar{gLam}\ \isavar{gApp}\ \isavar{gPair}\ \isavar{gSpl}\ \isavar{gInl}\ \isavar{gInr}\ \isavar{gCase}\ \isavar{gRefl}\ \isavar{gFinEl}\ \isavar{gFinRec}\ \isavar{gZero}\ \isavar{gSuc}\ \isavar{gRec}\ \isavar{gU}\ {\isasymequiv}\ \isaconst{gml{\isacharunderscore}{\kern0pt}fsig}\ \isavar{sS}\ \isavar{sEq}\ \isavar{sMem}\ \isavar{sAll}\ \isavar{W}\ \isavar{HS}\ \isavar{ent}\ \isavar{gPi}\ \isavar{gSig}\ \isavar{gPlus}\ \isavar{gId}\ \isavar{gFin}\ \isavar{gNat}\ \isavar{gLam}\ \isavar{gApp}\ \isavar{gPair}\ \isavar{gSpl}\ \isavar{gInl}\ \isavar{gInr}\ \isavar{gCase}\ \isavar{gRefl}\ \isavar{gFinEl}\ \isavar{gFinRec}\ \isavar{gZero}\ \isavar{gSuc}\ \isavar{gRec}\ {\isasymand}\ \isaconst{gml{\isacharunderscore}{\kern0pt}ufsig{\isacharunderscore}{\kern0pt}axioms}\ \isavar{W}\ \isavar{gU}}%
}%
\SNIP{Hybrids-Paper-Statements:thm:gml-ufsig-axioms-def-0}{%
\isakeywordONE{thm}\isamarkupfalse%
\ gml{\isacharunderscore}{\kern0pt}ufsig{\isacharunderscore}{\kern0pt}axioms{\isacharunderscore}{\kern0pt}def%
\isanewline%
}%
\SNIP{Hybrids-Paper-Statements:thm:gml-ufsig-axioms-def-1}{%
\isa{\isaconst{gml{\isacharunderscore}{\kern0pt}ufsig{\isacharunderscore}{\kern0pt}axioms}\ \isavar{W}\ \isavar{gU}\ {\isasymequiv}\ \isavar{W}\ \isavar{gU}}%
}%
\SNIP{Hybrids-Paper-Statements:thm:gml-urules-def-0}{%
\isakeywordONE{thm}\isamarkupfalse%
\ gml{\isacharunderscore}{\kern0pt}urules{\isacharunderscore}{\kern0pt}def%
\isanewline%
}%
\SNIP{Hybrids-Paper-Statements:thm:gml-urules-def-1}{%
\isa{\isaconst{gml{\isacharunderscore}{\kern0pt}urules}\ \isavar{Ty}\ \isavar{TyEq}\ \isavar{El}\ \isavar{ElEq}\ \isavar{Mor}\ {\isasymequiv}\ \isaconst{gml{\isacharunderscore}{\kern0pt}urules{\isacharunderscore}{\kern0pt}fin}\ \isavar{Ty}\ \isavar{TyEq}\ \isavar{El}\ \isavar{ElEq}\ \isavar{Mor}\ {\isasymand}\ \isaconst{gml{\isacharunderscore}{\kern0pt}urules{\isacharunderscore}{\kern0pt}axioms}\ \isavar{Ty}\ \isavar{TyEq}\ \isavar{El}\ \isavar{ElEq}}%
}%
\SNIP{Hybrids-Paper-Statements:thm:gml-urules-axioms-def-0}{%
\isakeywordONE{thm}\isamarkupfalse%
\ gml{\isacharunderscore}{\kern0pt}urules{\isacharunderscore}{\kern0pt}axioms{\isacharunderscore}{\kern0pt}def%
\isanewline%
}%
\SNIP{Hybrids-Paper-Statements:thm:gml-urules-axioms-def-1}{%
\isa{\isaconst{gml{\isacharunderscore}{\kern0pt}urules{\isacharunderscore}{\kern0pt}axioms}\ \isavar{Ty}\ \isavar{TyEq}\ \isavar{El}\ \isavar{ElEq}\ {\isasymequiv}\ {\isacharparenleft}{\kern0pt}{\isacharparenleft}{\kern0pt}{\isacharparenleft}{\kern0pt}{\isasymforall}\isabound{{\isasymGamma}}{\isachardot}{\kern0pt}\ \isavar{Ty}\ \isabound{{\isasymGamma}}\ \isaconst{gmluNat}{\isacharparenright}{\kern0pt}\ {\isasymand}\ {\isacharparenleft}{\kern0pt}{\isasymforall}\isabound{{\isasymGamma}}{\isachardot}{\kern0pt}\ \isavar{El}\ \isabound{{\isasymGamma}}\ \isaconst{gmluZero}\ \isaconst{gmluNat}{\isacharparenright}{\kern0pt}{\isacharparenright}{\kern0pt}\ {\isasymand}\ {\isacharparenleft}{\kern0pt}{\isasymforall}\isabound{{\isasymGamma}}\ \isabound{n}{\isachardot}{\kern0pt}\ \isavar{El}\ \isabound{{\isasymGamma}}\ \isabound{n}\ \isaconst{gmluNat}\ {\isasymlongrightarrow}\ \isavar{El}\ \isabound{{\isasymGamma}}\ {\isacharparenleft}{\kern0pt}\isaconst{gmluSuc}\ \isabound{n}{\isacharparenright}{\kern0pt}\ \isaconst{gmluNat}{\isacharparenright}{\kern0pt}\ {\isasymand}\ {\isacharparenleft}{\kern0pt}{\isasymforall}\isabound{{\isasymGamma}}\ \isabound{n}\ \isabound{n{\isacharprime}{\kern0pt}}{\isachardot}{\kern0pt}\ \isavar{ElEq}\ \isabound{{\isasymGamma}}\ \isabound{n}\ \isabound{n{\isacharprime}{\kern0pt}}\ \isaconst{gmluNat}\ {\isasymlongrightarrow}\ \isavar{ElEq}\ \isabound{{\isasymGamma}}\ {\isacharparenleft}{\kern0pt}\isaconst{gmluSuc}\ \isabound{n}{\isacharparenright}{\kern0pt}\ {\isacharparenleft}{\kern0pt}\isaconst{gmluSuc}\ \isabound{n{\isacharprime}{\kern0pt}}{\isacharparenright}{\kern0pt}\ \isaconst{gmluNat}{\isacharparenright}{\kern0pt}\ {\isasymand}\ {\isacharparenleft}{\kern0pt}{\isasymforall}\isabound{{\isasymGamma}}\ \isabound{C}\ \isabound{z}\ \isabound{s}\ \isabound{n}{\isachardot}{\kern0pt}\ \isavar{Ty}\ {\isacharparenleft}{\kern0pt}\isaconst{gmluNat}\ {\isacharhash}{\kern0pt}\ \isabound{{\isasymGamma}}{\isacharparenright}{\kern0pt}\ \isabound{C}\ {\isasymlongrightarrow}\ \isavar{El}\ \isabound{{\isasymGamma}}\ \isabound{z}\ {\isacharparenleft}{\kern0pt}\isaconst{gml{\isacharunderscore}{\kern0pt}uinstT}\ \isaconst{gmluZero}\ \isabound{C}{\isacharparenright}{\kern0pt}\ {\isasymlongrightarrow}\ \isavar{El}\ {\isacharparenleft}{\kern0pt}\isabound{C}\ {\isacharhash}{\kern0pt}\ \isaconst{gmluNat}\ {\isacharhash}{\kern0pt}\ \isabound{{\isasymGamma}}{\isacharparenright}{\kern0pt}\ \isabound{s}\ {\isacharparenleft}{\kern0pt}\isaconst{gml{\isacharunderscore}{\kern0pt}umSuc}\ \isabound{C}{\isacharparenright}{\kern0pt}\ {\isasymlongrightarrow}\ \isavar{El}\ \isabound{{\isasymGamma}}\ \isabound{n}\ \isaconst{gmluNat}\ {\isasymlongrightarrow}\ \isavar{El}\ \isabound{{\isasymGamma}}\ {\isacharparenleft}{\kern0pt}\isaconst{gmluRec}\ \isabound{C}\ \isabound{z}\ \isabound{s}\ \isabound{n}{\isacharparenright}{\kern0pt}\ {\isacharparenleft}{\kern0pt}\isaconst{gml{\isacharunderscore}{\kern0pt}uinstT}\ \isabound{n}\ \isabound{C}{\isacharparenright}{\kern0pt}{\isacharparenright}{\kern0pt}{\isacharparenright}{\kern0pt}\ {\isasymand}\ {\isacharparenleft}{\kern0pt}{\isacharparenleft}{\kern0pt}{\isasymforall}\isabound{{\isasymGamma}}\ \isabound{C}\ \isabound{C{\isacharprime}{\kern0pt}}\ \isabound{z}\ \isabound{z{\isacharprime}{\kern0pt}}\ \isabound{s}\ \isabound{s{\isacharprime}{\kern0pt}}\ \isabound{n}\ \isabound{n{\isacharprime}{\kern0pt}}{\isachardot}{\kern0pt}\ \isavar{Ty}\ {\isacharparenleft}{\kern0pt}\isaconst{gmluNat}\ {\isacharhash}{\kern0pt}\ \isabound{{\isasymGamma}}{\isacharparenright}{\kern0pt}\ \isabound{C}\ {\isasymlongrightarrow}\ \isavar{TyEq}\ {\isacharparenleft}{\kern0pt}\isaconst{gmluNat}\ {\isacharhash}{\kern0pt}\ \isabound{{\isasymGamma}}{\isacharparenright}{\kern0pt}\ \isabound{C}\ \isabound{C{\isacharprime}{\kern0pt}}\ {\isasymlongrightarrow}\ \isavar{ElEq}\ \isabound{{\isasymGamma}}\ \isabound{z}\ \isabound{z{\isacharprime}{\kern0pt}}\ {\isacharparenleft}{\kern0pt}\isaconst{gml{\isacharunderscore}{\kern0pt}uinstT}\ \isaconst{gmluZero}\ \isabound{C}{\isacharparenright}{\kern0pt}\ {\isasymlongrightarrow}\ \isavar{ElEq}\ {\isacharparenleft}{\kern0pt}\isabound{C}\ {\isacharhash}{\kern0pt}\ \isaconst{gmluNat}\ {\isacharhash}{\kern0pt}\ \isabound{{\isasymGamma}}{\isacharparenright}{\kern0pt}\ \isabound{s}\ \isabound{s{\isacharprime}{\kern0pt}}\ {\isacharparenleft}{\kern0pt}\isaconst{gml{\isacharunderscore}{\kern0pt}umSuc}\ \isabound{C}{\isacharparenright}{\kern0pt}\ {\isasymlongrightarrow}\ \isavar{ElEq}\ \isabound{{\isasymGamma}}\ \isabound{n}\ \isabound{n{\isacharprime}{\kern0pt}}\ \isaconst{gmluNat}\ {\isasymlongrightarrow}\ \isavar{ElEq}\ \isabound{{\isasymGamma}}\ {\isacharparenleft}{\kern0pt}\isaconst{gmluRec}\ \isabound{C}\ \isabound{z}\ \isabound{s}\ \isabound{n}{\isacharparenright}{\kern0pt}\ {\isacharparenleft}{\kern0pt}\isaconst{gmluRec}\ \isabound{C{\isacharprime}{\kern0pt}}\ \isabound{z{\isacharprime}{\kern0pt}}\ \isabound{s{\isacharprime}{\kern0pt}}\ \isabound{n{\isacharprime}{\kern0pt}}{\isacharparenright}{\kern0pt}\ {\isacharparenleft}{\kern0pt}\isaconst{gml{\isacharunderscore}{\kern0pt}uinstT}\ \isabound{n}\ \isabound{C}{\isacharparenright}{\kern0pt}{\isacharparenright}{\kern0pt}\ {\isasymand}\ {\isacharparenleft}{\kern0pt}{\isasymforall}\isabound{{\isasymGamma}}\ \isabound{C}\ \isabound{z}\ \isabound{s}{\isachardot}{\kern0pt}\ \isavar{Ty}\ {\isacharparenleft}{\kern0pt}\isaconst{gmluNat}\ {\isacharhash}{\kern0pt}\ \isabound{{\isasymGamma}}{\isacharparenright}{\kern0pt}\ \isabound{C}\ {\isasymlongrightarrow}\ \isavar{El}\ \isabound{{\isasymGamma}}\ \isabound{z}\ {\isacharparenleft}{\kern0pt}\isaconst{gml{\isacharunderscore}{\kern0pt}uinstT}\ \isaconst{gmluZero}\ \isabound{C}{\isacharparenright}{\kern0pt}\ {\isasymlongrightarrow}\ \isavar{El}\ {\isacharparenleft}{\kern0pt}\isabound{C}\ {\isacharhash}{\kern0pt}\ \isaconst{gmluNat}\ {\isacharhash}{\kern0pt}\ \isabound{{\isasymGamma}}{\isacharparenright}{\kern0pt}\ \isabound{s}\ {\isacharparenleft}{\kern0pt}\isaconst{gml{\isacharunderscore}{\kern0pt}umSuc}\ \isabound{C}{\isacharparenright}{\kern0pt}\ {\isasymlongrightarrow}\ \isavar{ElEq}\ \isabound{{\isasymGamma}}\ {\isacharparenleft}{\kern0pt}\isaconst{gmluRec}\ \isabound{C}\ \isabound{z}\ \isabound{s}\ \isaconst{gmluZero}{\isacharparenright}{\kern0pt}\ \isabound{z}\ {\isacharparenleft}{\kern0pt}\isaconst{gml{\isacharunderscore}{\kern0pt}uinstT}\ \isaconst{gmluZero}\ \isabound{C}{\isacharparenright}{\kern0pt}{\isacharparenright}{\kern0pt}{\isacharparenright}{\kern0pt}\ {\isasymand}\ {\isacharparenleft}{\kern0pt}{\isasymforall}\isabound{{\isasymGamma}}\ \isabound{C}\ \isabound{z}\ \isabound{s}\ \isabound{n}{\isachardot}{\kern0pt}\ \isavar{Ty}\ {\isacharparenleft}{\kern0pt}\isaconst{gmluNat}\ {\isacharhash}{\kern0pt}\ \isabound{{\isasymGamma}}{\isacharparenright}{\kern0pt}\ \isabound{C}\ {\isasymlongrightarrow}\ \isavar{El}\ \isabound{{\isasymGamma}}\ \isabound{z}\ {\isacharparenleft}{\kern0pt}\isaconst{gml{\isacharunderscore}{\kern0pt}uinstT}\ \isaconst{gmluZero}\ \isabound{C}{\isacharparenright}{\kern0pt}\ {\isasymlongrightarrow}\ \isavar{El}\ {\isacharparenleft}{\kern0pt}\isabound{C}\ {\isacharhash}{\kern0pt}\ \isaconst{gmluNat}\ {\isacharhash}{\kern0pt}\ \isabound{{\isasymGamma}}{\isacharparenright}{\kern0pt}\ \isabound{s}\ {\isacharparenleft}{\kern0pt}\isaconst{gml{\isacharunderscore}{\kern0pt}umSuc}\ \isabound{C}{\isacharparenright}{\kern0pt}\ {\isasymlongrightarrow}\ \isavar{El}\ \isabound{{\isasymGamma}}\ \isabound{n}\ \isaconst{gmluNat}\ {\isasymlongrightarrow}\ \isavar{ElEq}\ \isabound{{\isasymGamma}}\ {\isacharparenleft}{\kern0pt}\isaconst{gmluRec}\ \isabound{C}\ \isabound{z}\ \isabound{s}\ {\isacharparenleft}{\kern0pt}\isaconst{gmluSuc}\ \isabound{n}{\isacharparenright}{\kern0pt}{\isacharparenright}{\kern0pt}\ {\isacharparenleft}{\kern0pt}\isaconst{gml{\isacharunderscore}{\kern0pt}uinst{\isadigit{2}}O}\ \isabound{n}\ {\isacharparenleft}{\kern0pt}\isaconst{gmluRec}\ \isabound{C}\ \isabound{z}\ \isabound{s}\ \isabound{n}{\isacharparenright}{\kern0pt}\ \isabound{s}{\isacharparenright}{\kern0pt}\ {\isacharparenleft}{\kern0pt}\isaconst{gml{\isacharunderscore}{\kern0pt}uinstT}\ {\isacharparenleft}{\kern0pt}\isaconst{gmluSuc}\ \isabound{n}{\isacharparenright}{\kern0pt}\ \isabound{C}{\isacharparenright}{\kern0pt}{\isacharparenright}{\kern0pt}\ {\isasymand}\ {\isacharparenleft}{\kern0pt}{\isasymforall}\isabound{{\isasymGamma}}{\isachardot}{\kern0pt}\ \isavar{El}\ \isabound{{\isasymGamma}}\ \isaconst{gmluCNat}\ \isaconst{gmluU}{\isacharparenright}{\kern0pt}\ {\isasymand}\ {\isacharparenleft}{\kern0pt}{\isasymforall}\isabound{{\isasymGamma}}{\isachardot}{\kern0pt}\ \isavar{TyEq}\ \isabound{{\isasymGamma}}\ {\isacharparenleft}{\kern0pt}\isaconst{gmluT}\ \isaconst{gmluCNat}{\isacharparenright}{\kern0pt}\ \isaconst{gmluNat}{\isacharparenright}{\kern0pt}}%
}%
\SNIP{Hybrids-Paper-Statements:thm:gms-xpi-def-0}{%
\isakeywordONE{thm}\isamarkupfalse%
\ gms{\isacharunderscore}{\kern0pt}xpi{\isacharunderscore}{\kern0pt}def%
\isanewline%
}%
\SNIP{Hybrids-Paper-Statements:thm:gms-xpi-def-1}{%
\isa{\isaconst{gms{\isacharunderscore}{\kern0pt}xpi}\ \isavar{sC}\ \isavar{sT}\ \isavar{sTE}\ \isavar{sE}\ \isavar{sEE}\ \isavar{sExt}\ \isavar{sEmp}\ \isavar{stT}\ \isavar{stO}\ \isavar{sVr}\ \isavar{jsT}\ \isavar{jsO}\ \isavar{jV}\ \isavar{jlT}\ \isavar{jlO}\ \isavar{jiT}\ \isavar{jiO}\ \isavar{ji{\isadigit{2}}O}\ \isavar{eT}\ \isavar{eO}\ \isavar{jPi}\ \isavar{jLam}\ \isavar{jApp}\ \isavar{tPi}\ \isavar{tLam}\ \isavar{tApp}\ {\isasymequiv}\ \isaconst{gms{\isacharunderscore}{\kern0pt}psig}\ \isavar{sC}\ \isavar{sT}\ \isavar{sTE}\ \isavar{sE}\ \isavar{sEE}\ \isavar{sExt}\ \isavar{sEmp}\ \isavar{stT}\ \isavar{stO}\ \isavar{sVr}\ \isavar{jsT}\ \isavar{jsO}\ \isavar{jV}\ \isavar{jlT}\ \isavar{jlO}\ \isavar{jiT}\ \isavar{jiO}\ \isavar{ji{\isadigit{2}}O}\ \isavar{eT}\ \isavar{eO}\ {\isasymand}\ \isaconst{gms{\isacharunderscore}{\kern0pt}xpi{\isacharunderscore}{\kern0pt}axioms}\ \isavar{sT}\ \isavar{sTE}\ \isavar{sE}\ \isavar{sEE}\ \isavar{sExt}\ \isavar{stT}\ \isavar{stO}\ \isavar{sVr}\ \isavar{eT}\ \isavar{eO}\ \isavar{jPi}\ \isavar{jLam}\ \isavar{jApp}\ \isavar{tPi}\ \isavar{tLam}\ \isavar{tApp}}%
}%
\SNIP{Hybrids-Paper-Statements:thm:gms-xpi-axioms-def-0}{%
\isakeywordONE{thm}\isamarkupfalse%
\ gms{\isacharunderscore}{\kern0pt}xpi{\isacharunderscore}{\kern0pt}axioms{\isacharunderscore}{\kern0pt}def%
\isanewline%
}%
\SNIP{Hybrids-Paper-Statements:thm:gms-xpi-axioms-def-1}{%
\isa{\isaconst{gms{\isacharunderscore}{\kern0pt}xpi{\isacharunderscore}{\kern0pt}axioms}\ \isavar{sT}\ \isavar{sTE}\ \isavar{sE}\ \isavar{sEE}\ \isavar{sExt}\ \isavar{stT}\ \isavar{stO}\ \isavar{sVr}\ \isavar{eT}\ \isavar{eO}\ \isavar{jPi}\ \isavar{jLam}\ \isavar{jApp}\ \isavar{tPi}\ \isavar{tLam}\ \isavar{tApp}\ {\isasymequiv}\ {\isacharparenleft}{\kern0pt}{\isacharparenleft}{\kern0pt}{\isacharparenleft}{\kern0pt}{\isasymforall}\isabound{A}\ \isabound{B}{\isachardot}{\kern0pt}\ \isavar{eT}\ {\isacharparenleft}{\kern0pt}\isavar{jPi}\ \isabound{A}\ \isabound{B}{\isacharparenright}{\kern0pt}\ {\isacharequal}{\kern0pt}\ \isavar{tPi}\ {\isacharparenleft}{\kern0pt}\isavar{eT}\ \isabound{A}{\isacharparenright}{\kern0pt}\ {\isacharparenleft}{\kern0pt}\isavar{eT}\ \isabound{B}{\isacharparenright}{\kern0pt}{\isacharparenright}{\kern0pt}\ {\isasymand}\ {\isacharparenleft}{\kern0pt}{\isasymforall}\isabound{A}\ \isabound{b}{\isachardot}{\kern0pt}\ \isavar{eO}\ {\isacharparenleft}{\kern0pt}\isavar{jLam}\ \isabound{A}\ \isabound{b}{\isacharparenright}{\kern0pt}\ {\isacharequal}{\kern0pt}\ \isavar{tLam}\ {\isacharparenleft}{\kern0pt}\isavar{eO}\ \isabound{b}{\isacharparenright}{\kern0pt}{\isacharparenright}{\kern0pt}\ {\isasymand}\ {\isacharparenleft}{\kern0pt}{\isasymforall}\isabound{a{\isadigit{1}}}\ \isabound{a{\isadigit{2}}}{\isachardot}{\kern0pt}\ \isavar{eO}\ {\isacharparenleft}{\kern0pt}\isavar{jApp}\ \isabound{a{\isadigit{1}}}\ \isabound{a{\isadigit{2}}}{\isacharparenright}{\kern0pt}\ {\isacharequal}{\kern0pt}\ \isavar{tApp}\ {\isacharparenleft}{\kern0pt}\isavar{eO}\ \isabound{a{\isadigit{1}}}{\isacharparenright}{\kern0pt}\ {\isacharparenleft}{\kern0pt}\isavar{eO}\ \isabound{a{\isadigit{2}}}{\isacharparenright}{\kern0pt}{\isacharparenright}{\kern0pt}{\isacharparenright}{\kern0pt}\ {\isasymand}\ {\isacharparenleft}{\kern0pt}{\isacharparenleft}{\kern0pt}{\isasymforall}\isabound{{\isasymtau}}\ \isabound{X}\ \isabound{Y}{\isachardot}{\kern0pt}\ \isavar{stT}\ \isabound{{\isasymtau}}\ {\isacharparenleft}{\kern0pt}\isavar{tPi}\ \isabound{X}\ \isabound{Y}{\isacharparenright}{\kern0pt}\ {\isacharequal}{\kern0pt}\ \isavar{tPi}\ {\isacharparenleft}{\kern0pt}\isavar{stT}\ \isabound{{\isasymtau}}\ \isabound{X}{\isacharparenright}{\kern0pt}\ {\isacharparenleft}{\kern0pt}\isavar{stT}\ {\isacharparenleft}{\kern0pt}\isaconst{gms{\isacharunderscore}{\kern0pt}tgt{\isachardot}{\kern0pt}gms{\isacharunderscore}{\kern0pt}sup}\ \isavar{stO}\ \isavar{sVr}\ \isabound{{\isasymtau}}{\isacharparenright}{\kern0pt}\ \isabound{Y}{\isacharparenright}{\kern0pt}{\isacharparenright}{\kern0pt}\ {\isasymand}\ {\isacharparenleft}{\kern0pt}{\isasymforall}\isabound{{\isasymtau}}\ \isabound{y}{\isachardot}{\kern0pt}\ \isavar{stO}\ \isabound{{\isasymtau}}\ {\isacharparenleft}{\kern0pt}\isavar{tLam}\ \isabound{y}{\isacharparenright}{\kern0pt}\ {\isacharequal}{\kern0pt}\ \isavar{tLam}\ {\isacharparenleft}{\kern0pt}\isavar{stO}\ {\isacharparenleft}{\kern0pt}\isaconst{gms{\isacharunderscore}{\kern0pt}tgt{\isachardot}{\kern0pt}gms{\isacharunderscore}{\kern0pt}sup}\ \isavar{stO}\ \isavar{sVr}\ \isabound{{\isasymtau}}{\isacharparenright}{\kern0pt}\ \isabound{y}{\isacharparenright}{\kern0pt}{\isacharparenright}{\kern0pt}{\isacharparenright}{\kern0pt}\ {\isasymand}\ {\isacharparenleft}{\kern0pt}{\isasymforall}\isabound{{\isasymtau}}\ \isabound{w}\ \isabound{x}{\isachardot}{\kern0pt}\ \isavar{stO}\ \isabound{{\isasymtau}}\ {\isacharparenleft}{\kern0pt}\isavar{tApp}\ \isabound{w}\ \isabound{x}{\isacharparenright}{\kern0pt}\ {\isacharequal}{\kern0pt}\ \isavar{tApp}\ {\isacharparenleft}{\kern0pt}\isavar{stO}\ \isabound{{\isasymtau}}\ \isabound{w}{\isacharparenright}{\kern0pt}\ {\isacharparenleft}{\kern0pt}\isavar{stO}\ \isabound{{\isasymtau}}\ \isabound{x}{\isacharparenright}{\kern0pt}{\isacharparenright}{\kern0pt}\ {\isasymand}\ {\isacharparenleft}{\kern0pt}{\isasymforall}\isabound{{\isasymDelta}}\ \isabound{X}\ \isabound{Y}{\isachardot}{\kern0pt}\ \isavar{sT}\ \isabound{{\isasymDelta}}\ \isabound{X}\ {\isasymlongrightarrow}\ \isavar{sT}\ {\isacharparenleft}{\kern0pt}\isavar{sExt}\ \isabound{X}\ \isabound{{\isasymDelta}}{\isacharparenright}{\kern0pt}\ \isabound{Y}\ {\isasymlongrightarrow}\ \isavar{sT}\ \isabound{{\isasymDelta}}\ {\isacharparenleft}{\kern0pt}\isavar{tPi}\ \isabound{X}\ \isabound{Y}{\isacharparenright}{\kern0pt}{\isacharparenright}{\kern0pt}{\isacharparenright}{\kern0pt}\ {\isasymand}\ {\isacharparenleft}{\kern0pt}{\isacharparenleft}{\kern0pt}{\isasymforall}\isabound{{\isasymDelta}}\ \isabound{X}\ \isabound{X{\isacharprime}{\kern0pt}}\ \isabound{Y}\ \isabound{Y{\isacharprime}{\kern0pt}}{\isachardot}{\kern0pt}\ \isavar{sTE}\ \isabound{{\isasymDelta}}\ \isabound{X}\ \isabound{X{\isacharprime}{\kern0pt}}\ {\isasymlongrightarrow}\ \isavar{sTE}\ {\isacharparenleft}{\kern0pt}\isavar{sExt}\ \isabound{X}\ \isabound{{\isasymDelta}}{\isacharparenright}{\kern0pt}\ \isabound{Y}\ \isabound{Y{\isacharprime}{\kern0pt}}\ {\isasymlongrightarrow}\ \isavar{sTE}\ \isabound{{\isasymDelta}}\ {\isacharparenleft}{\kern0pt}\isavar{tPi}\ \isabound{X}\ \isabound{Y}{\isacharparenright}{\kern0pt}\ {\isacharparenleft}{\kern0pt}\isavar{tPi}\ \isabound{X{\isacharprime}{\kern0pt}}\ \isabound{Y{\isacharprime}{\kern0pt}}{\isacharparenright}{\kern0pt}{\isacharparenright}{\kern0pt}\ {\isasymand}\ {\isacharparenleft}{\kern0pt}{\isasymforall}\isabound{X}\ \isabound{{\isasymDelta}}\ \isabound{y}\ \isabound{Y}{\isachardot}{\kern0pt}\ \isavar{sE}\ {\isacharparenleft}{\kern0pt}\isavar{sExt}\ \isabound{X}\ \isabound{{\isasymDelta}}{\isacharparenright}{\kern0pt}\ \isabound{y}\ \isabound{Y}\ {\isasymlongrightarrow}\ \isavar{sT}\ \isabound{{\isasymDelta}}\ {\isacharparenleft}{\kern0pt}\isavar{tPi}\ \isabound{X}\ \isabound{Y}{\isacharparenright}{\kern0pt}\ {\isasymlongrightarrow}\ \isavar{sE}\ \isabound{{\isasymDelta}}\ {\isacharparenleft}{\kern0pt}\isavar{tLam}\ \isabound{y}{\isacharparenright}{\kern0pt}\ {\isacharparenleft}{\kern0pt}\isavar{tPi}\ \isabound{X}\ \isabound{Y}{\isacharparenright}{\kern0pt}{\isacharparenright}{\kern0pt}\ {\isasymand}\ {\isacharparenleft}{\kern0pt}{\isasymforall}\isabound{X}\ \isabound{{\isasymDelta}}\ \isabound{y}\ \isabound{y{\isacharprime}{\kern0pt}}\ \isabound{Y}{\isachardot}{\kern0pt}\ \isavar{sEE}\ {\isacharparenleft}{\kern0pt}\isavar{sExt}\ \isabound{X}\ \isabound{{\isasymDelta}}{\isacharparenright}{\kern0pt}\ \isabound{y}\ \isabound{y{\isacharprime}{\kern0pt}}\ \isabound{Y}\ {\isasymlongrightarrow}\ \isavar{sT}\ \isabound{{\isasymDelta}}\ {\isacharparenleft}{\kern0pt}\isavar{tPi}\ \isabound{X}\ \isabound{Y}{\isacharparenright}{\kern0pt}\ {\isasymlongrightarrow}\ \isavar{sEE}\ \isabound{{\isasymDelta}}\ {\isacharparenleft}{\kern0pt}\isavar{tLam}\ \isabound{y}{\isacharparenright}{\kern0pt}\ {\isacharparenleft}{\kern0pt}\isavar{tLam}\ \isabound{y{\isacharprime}{\kern0pt}}{\isacharparenright}{\kern0pt}\ {\isacharparenleft}{\kern0pt}\isavar{tPi}\ \isabound{X}\ \isabound{Y}{\isacharparenright}{\kern0pt}{\isacharparenright}{\kern0pt}{\isacharparenright}{\kern0pt}\ {\isasymand}\ {\isacharparenleft}{\kern0pt}{\isacharparenleft}{\kern0pt}{\isasymforall}\isabound{{\isasymDelta}}\ \isabound{w}\ \isabound{X}\ \isabound{Y}\ \isabound{x}{\isachardot}{\kern0pt}\ \isavar{sE}\ \isabound{{\isasymDelta}}\ \isabound{w}\ {\isacharparenleft}{\kern0pt}\isavar{tPi}\ \isabound{X}\ \isabound{Y}{\isacharparenright}{\kern0pt}\ {\isasymlongrightarrow}\ \isavar{sE}\ \isabound{{\isasymDelta}}\ \isabound{x}\ \isabound{X}\ {\isasymlongrightarrow}\ \isavar{sT}\ \isabound{{\isasymDelta}}\ {\isacharparenleft}{\kern0pt}\isavar{stT}\ {\isacharparenleft}{\kern0pt}\isaconst{case{\isacharunderscore}{\kern0pt}nat}\ \isabound{x}\ \isavar{sVr}{\isacharparenright}{\kern0pt}\ \isabound{Y}{\isacharparenright}{\kern0pt}\ {\isasymlongrightarrow}\ \isavar{sE}\ \isabound{{\isasymDelta}}\ {\isacharparenleft}{\kern0pt}\isavar{tApp}\ \isabound{w}\ \isabound{x}{\isacharparenright}{\kern0pt}\ {\isacharparenleft}{\kern0pt}\isavar{stT}\ {\isacharparenleft}{\kern0pt}\isaconst{case{\isacharunderscore}{\kern0pt}nat}\ \isabound{x}\ \isavar{sVr}{\isacharparenright}{\kern0pt}\ \isabound{Y}{\isacharparenright}{\kern0pt}{\isacharparenright}{\kern0pt}\ {\isasymand}\ {\isacharparenleft}{\kern0pt}{\isasymforall}\isabound{{\isasymDelta}}\ \isabound{w}\ \isabound{w{\isacharprime}{\kern0pt}}\ \isabound{X}\ \isabound{Y}\ \isabound{x}\ \isabound{x{\isacharprime}{\kern0pt}}{\isachardot}{\kern0pt}\ \isavar{sEE}\ \isabound{{\isasymDelta}}\ \isabound{w}\ \isabound{w{\isacharprime}{\kern0pt}}\ {\isacharparenleft}{\kern0pt}\isavar{tPi}\ \isabound{X}\ \isabound{Y}{\isacharparenright}{\kern0pt}\ {\isasymlongrightarrow}\ \isavar{sEE}\ \isabound{{\isasymDelta}}\ \isabound{x}\ \isabound{x{\isacharprime}{\kern0pt}}\ \isabound{X}\ {\isasymlongrightarrow}\ \isavar{sT}\ \isabound{{\isasymDelta}}\ {\isacharparenleft}{\kern0pt}\isavar{stT}\ {\isacharparenleft}{\kern0pt}\isaconst{case{\isacharunderscore}{\kern0pt}nat}\ \isabound{x}\ \isavar{sVr}{\isacharparenright}{\kern0pt}\ \isabound{Y}{\isacharparenright}{\kern0pt}\ {\isasymlongrightarrow}\ \isavar{sEE}\ \isabound{{\isasymDelta}}\ {\isacharparenleft}{\kern0pt}\isavar{tApp}\ \isabound{w}\ \isabound{x}{\isacharparenright}{\kern0pt}\ {\isacharparenleft}{\kern0pt}\isavar{tApp}\ \isabound{w{\isacharprime}{\kern0pt}}\ \isabound{x{\isacharprime}{\kern0pt}}{\isacharparenright}{\kern0pt}\ {\isacharparenleft}{\kern0pt}\isavar{stT}\ {\isacharparenleft}{\kern0pt}\isaconst{case{\isacharunderscore}{\kern0pt}nat}\ \isabound{x}\ \isavar{sVr}{\isacharparenright}{\kern0pt}\ \isabound{Y}{\isacharparenright}{\kern0pt}{\isacharparenright}{\kern0pt}{\isacharparenright}{\kern0pt}\ {\isasymand}\ {\isacharparenleft}{\kern0pt}{\isasymforall}\isabound{{\isasymDelta}}\ \isabound{x}\ \isabound{X}\ \isabound{y}\ \isabound{Y}{\isachardot}{\kern0pt}\ \isavar{sE}\ \isabound{{\isasymDelta}}\ \isabound{x}\ \isabound{X}\ {\isasymlongrightarrow}\ \isavar{sE}\ {\isacharparenleft}{\kern0pt}\isavar{sExt}\ \isabound{X}\ \isabound{{\isasymDelta}}{\isacharparenright}{\kern0pt}\ \isabound{y}\ \isabound{Y}\ {\isasymlongrightarrow}\ \isavar{sT}\ \isabound{{\isasymDelta}}\ {\isacharparenleft}{\kern0pt}\isavar{stT}\ {\isacharparenleft}{\kern0pt}\isaconst{case{\isacharunderscore}{\kern0pt}nat}\ \isabound{x}\ \isavar{sVr}{\isacharparenright}{\kern0pt}\ \isabound{Y}{\isacharparenright}{\kern0pt}\ {\isasymlongrightarrow}\ \isavar{sEE}\ \isabound{{\isasymDelta}}\ {\isacharparenleft}{\kern0pt}\isavar{tApp}\ {\isacharparenleft}{\kern0pt}\isavar{tLam}\ \isabound{y}{\isacharparenright}{\kern0pt}\ \isabound{x}{\isacharparenright}{\kern0pt}\ {\isacharparenleft}{\kern0pt}\isavar{stO}\ {\isacharparenleft}{\kern0pt}\isaconst{case{\isacharunderscore}{\kern0pt}nat}\ \isabound{x}\ \isavar{sVr}{\isacharparenright}{\kern0pt}\ \isabound{y}{\isacharparenright}{\kern0pt}\ {\isacharparenleft}{\kern0pt}\isavar{stT}\ {\isacharparenleft}{\kern0pt}\isaconst{case{\isacharunderscore}{\kern0pt}nat}\ \isabound{x}\ \isavar{sVr}{\isacharparenright}{\kern0pt}\ \isabound{Y}{\isacharparenright}{\kern0pt}{\isacharparenright}{\kern0pt}\ {\isasymand}\ {\isacharparenleft}{\kern0pt}{\isasymforall}\isabound{{\isasymDelta}}\ \isabound{w}\ \isabound{X}\ \isabound{Y}{\isachardot}{\kern0pt}\ \isavar{sE}\ \isabound{{\isasymDelta}}\ \isabound{w}\ {\isacharparenleft}{\kern0pt}\isavar{tPi}\ \isabound{X}\ \isabound{Y}{\isacharparenright}{\kern0pt}\ {\isasymlongrightarrow}\ \isavar{sT}\ \isabound{{\isasymDelta}}\ {\isacharparenleft}{\kern0pt}\isavar{tPi}\ \isabound{X}\ \isabound{Y}{\isacharparenright}{\kern0pt}\ {\isasymlongrightarrow}\ \isavar{sEE}\ \isabound{{\isasymDelta}}\ {\isacharparenleft}{\kern0pt}\isavar{tLam}\ {\isacharparenleft}{\kern0pt}\isavar{tApp}\ {\isacharparenleft}{\kern0pt}\isavar{stO}\ {\isacharparenleft}{\kern0pt}{\isasymlambda}\isabound{j}{\isachardot}{\kern0pt}\ \isavar{sVr}\ {\isacharparenleft}{\kern0pt}\isaconst{Suc}\ \isabound{j}{\isacharparenright}{\kern0pt}{\isacharparenright}{\kern0pt}\ \isabound{w}{\isacharparenright}{\kern0pt}\ {\isacharparenleft}{\kern0pt}\isavar{sVr}\ {\isadigit{0}}{\isacharparenright}{\kern0pt}{\isacharparenright}{\kern0pt}{\isacharparenright}{\kern0pt}\ \isabound{w}\ {\isacharparenleft}{\kern0pt}\isavar{tPi}\ \isabound{X}\ \isabound{Y}{\isacharparenright}{\kern0pt}{\isacharparenright}{\kern0pt}}%
}%
\SNIP{Hybrids-Paper-Statements:thm:gms-xpiG-def-0}{%
\isakeywordONE{thm}\isamarkupfalse%
\ gms{\isacharunderscore}{\kern0pt}xpiG{\isacharunderscore}{\kern0pt}def%
\isanewline%
}%
\SNIP{Hybrids-Paper-Statements:thm:gms-xpiG-def-1}{%
\isa{\isaconst{gms{\isacharunderscore}{\kern0pt}xpiG}\ \isavar{sC}\ \isavar{sT}\ \isavar{sTE}\ \isavar{sE}\ \isavar{sEE}\ \isavar{sExt}\ \isavar{sEmp}\ \isavar{stT}\ \isavar{stO}\ \isavar{sVr}\ \isavar{jsT}\ \isavar{jsO}\ \isavar{jV}\ \isavar{jlT}\ \isavar{jlO}\ \isavar{jiT}\ \isavar{jiO}\ \isavar{ji{\isadigit{2}}O}\ \isavar{eT}\ \isavar{eO}\ \isavar{jPi}\ \isavar{jLam}\ \isavar{jApp}\ \isavar{tPi}\ \isavar{tLam}\ \isavar{tApp}\ \isavar{tAdm}\ \isavar{jAdm}\ {\isasymequiv}\ \isaconst{gms{\isacharunderscore}{\kern0pt}psig}\ \isavar{sC}\ \isavar{sT}\ \isavar{sTE}\ \isavar{sE}\ \isavar{sEE}\ \isavar{sExt}\ \isavar{sEmp}\ \isavar{stT}\ \isavar{stO}\ \isavar{sVr}\ \isavar{jsT}\ \isavar{jsO}\ \isavar{jV}\ \isavar{jlT}\ \isavar{jlO}\ \isavar{jiT}\ \isavar{jiO}\ \isavar{ji{\isadigit{2}}O}\ \isavar{eT}\ \isavar{eO}\ {\isasymand}\ \isaconst{gms{\isacharunderscore}{\kern0pt}xpiG{\isacharunderscore}{\kern0pt}axioms}\ \isavar{sT}\ \isavar{sTE}\ \isavar{sE}\ \isavar{sEE}\ \isavar{sExt}\ \isavar{stT}\ \isavar{stO}\ \isavar{sVr}\ \isavar{eT}\ \isavar{eO}\ \isavar{jPi}\ \isavar{jLam}\ \isavar{jApp}\ \isavar{tPi}\ \isavar{tLam}\ \isavar{tApp}\ \isavar{tAdm}\ \isavar{jAdm}}%
}%
\SNIP{Hybrids-Paper-Statements:thm:gms-xpiG-axioms-def-0}{%
\isakeywordONE{thm}\isamarkupfalse%
\ gms{\isacharunderscore}{\kern0pt}xpiG{\isacharunderscore}{\kern0pt}axioms{\isacharunderscore}{\kern0pt}def%
\isanewline%
}%
\SNIP{Hybrids-Paper-Statements:thm:gms-xpiG-axioms-def-1}{%
\isa{\isaconst{gms{\isacharunderscore}{\kern0pt}xpiG{\isacharunderscore}{\kern0pt}axioms}\ \isavar{sT}\ \isavar{sTE}\ \isavar{sE}\ \isavar{sEE}\ \isavar{sExt}\ \isavar{stT}\ \isavar{stO}\ \isavar{sVr}\ \isavar{eT}\ \isavar{eO}\ \isavar{jPi}\ \isavar{jLam}\ \isavar{jApp}\ \isavar{tPi}\ \isavar{tLam}\ \isavar{tApp}\ \isavar{tAdm}\ \isavar{jAdm}\ {\isasymequiv}\ {\isacharparenleft}{\kern0pt}{\isacharparenleft}{\kern0pt}{\isacharparenleft}{\kern0pt}{\isasymforall}\isabound{A}\ \isabound{B}{\isachardot}{\kern0pt}\ \isavar{eT}\ {\isacharparenleft}{\kern0pt}\isavar{jPi}\ \isabound{A}\ \isabound{B}{\isacharparenright}{\kern0pt}\ {\isacharequal}{\kern0pt}\ \isavar{tPi}\ {\isacharparenleft}{\kern0pt}\isavar{eT}\ \isabound{A}{\isacharparenright}{\kern0pt}\ {\isacharparenleft}{\kern0pt}\isavar{eT}\ \isabound{B}{\isacharparenright}{\kern0pt}{\isacharparenright}{\kern0pt}\ {\isasymand}\ {\isacharparenleft}{\kern0pt}{\isasymforall}\isabound{A}\ \isabound{b}{\isachardot}{\kern0pt}\ \isavar{eO}\ {\isacharparenleft}{\kern0pt}\isavar{jLam}\ \isabound{A}\ \isabound{b}{\isacharparenright}{\kern0pt}\ {\isacharequal}{\kern0pt}\ \isavar{tLam}\ {\isacharparenleft}{\kern0pt}\isavar{eO}\ \isabound{b}{\isacharparenright}{\kern0pt}{\isacharparenright}{\kern0pt}\ {\isasymand}\ {\isacharparenleft}{\kern0pt}{\isasymforall}\isabound{a{\isadigit{1}}}\ \isabound{a{\isadigit{2}}}{\isachardot}{\kern0pt}\ \isavar{eO}\ {\isacharparenleft}{\kern0pt}\isavar{jApp}\ \isabound{a{\isadigit{1}}}\ \isabound{a{\isadigit{2}}}{\isacharparenright}{\kern0pt}\ {\isacharequal}{\kern0pt}\ \isavar{tApp}\ {\isacharparenleft}{\kern0pt}\isavar{eO}\ \isabound{a{\isadigit{1}}}{\isacharparenright}{\kern0pt}\ {\isacharparenleft}{\kern0pt}\isavar{eO}\ \isabound{a{\isadigit{2}}}{\isacharparenright}{\kern0pt}{\isacharparenright}{\kern0pt}{\isacharparenright}{\kern0pt}\ {\isasymand}\ {\isacharparenleft}{\kern0pt}{\isacharparenleft}{\kern0pt}{\isasymforall}\isabound{{\isasymtau}}\ \isabound{X}\ \isabound{Y}{\isachardot}{\kern0pt}\ \isavar{stT}\ \isabound{{\isasymtau}}\ {\isacharparenleft}{\kern0pt}\isavar{tPi}\ \isabound{X}\ \isabound{Y}{\isacharparenright}{\kern0pt}\ {\isacharequal}{\kern0pt}\ \isavar{tPi}\ {\isacharparenleft}{\kern0pt}\isavar{stT}\ \isabound{{\isasymtau}}\ \isabound{X}{\isacharparenright}{\kern0pt}\ {\isacharparenleft}{\kern0pt}\isavar{stT}\ {\isacharparenleft}{\kern0pt}\isaconst{gms{\isacharunderscore}{\kern0pt}tgt{\isachardot}{\kern0pt}gms{\isacharunderscore}{\kern0pt}sup}\ \isavar{stO}\ \isavar{sVr}\ \isabound{{\isasymtau}}{\isacharparenright}{\kern0pt}\ \isabound{Y}{\isacharparenright}{\kern0pt}{\isacharparenright}{\kern0pt}\ {\isasymand}\ {\isacharparenleft}{\kern0pt}{\isasymforall}\isabound{{\isasymtau}}\ \isabound{y}{\isachardot}{\kern0pt}\ \isavar{stO}\ \isabound{{\isasymtau}}\ {\isacharparenleft}{\kern0pt}\isavar{tLam}\ \isabound{y}{\isacharparenright}{\kern0pt}\ {\isacharequal}{\kern0pt}\ \isavar{tLam}\ {\isacharparenleft}{\kern0pt}\isavar{stO}\ {\isacharparenleft}{\kern0pt}\isaconst{gms{\isacharunderscore}{\kern0pt}tgt{\isachardot}{\kern0pt}gms{\isacharunderscore}{\kern0pt}sup}\ \isavar{stO}\ \isavar{sVr}\ \isabound{{\isasymtau}}{\isacharparenright}{\kern0pt}\ \isabound{y}{\isacharparenright}{\kern0pt}{\isacharparenright}{\kern0pt}{\isacharparenright}{\kern0pt}\ {\isasymand}\ {\isacharparenleft}{\kern0pt}{\isasymforall}\isabound{{\isasymtau}}\ \isabound{w}\ \isabound{x}{\isachardot}{\kern0pt}\ \isavar{stO}\ \isabound{{\isasymtau}}\ {\isacharparenleft}{\kern0pt}\isavar{tApp}\ \isabound{w}\ \isabound{x}{\isacharparenright}{\kern0pt}\ {\isacharequal}{\kern0pt}\ \isavar{tApp}\ {\isacharparenleft}{\kern0pt}\isavar{stO}\ \isabound{{\isasymtau}}\ \isabound{w}{\isacharparenright}{\kern0pt}\ {\isacharparenleft}{\kern0pt}\isavar{stO}\ \isabound{{\isasymtau}}\ \isabound{x}{\isacharparenright}{\kern0pt}{\isacharparenright}{\kern0pt}\ {\isasymand}\ {\isacharparenleft}{\kern0pt}{\isasymforall}\isabound{X}\ \isabound{{\isasymDelta}}\ \isabound{Y}{\isachardot}{\kern0pt}\ \isavar{tAdm}\ \isabound{X}\ {\isasymlongrightarrow}\ \isavar{sT}\ \isabound{{\isasymDelta}}\ \isabound{X}\ {\isasymlongrightarrow}\ \isavar{sT}\ {\isacharparenleft}{\kern0pt}\isavar{sExt}\ \isabound{X}\ \isabound{{\isasymDelta}}{\isacharparenright}{\kern0pt}\ \isabound{Y}\ {\isasymlongrightarrow}\ \isavar{sT}\ \isabound{{\isasymDelta}}\ {\isacharparenleft}{\kern0pt}\isavar{tPi}\ \isabound{X}\ \isabound{Y}{\isacharparenright}{\kern0pt}{\isacharparenright}{\kern0pt}{\isacharparenright}{\kern0pt}\ {\isasymand}\ {\isacharparenleft}{\kern0pt}{\isacharparenleft}{\kern0pt}{\isacharparenleft}{\kern0pt}{\isasymforall}\isabound{X}\ \isabound{X{\isacharprime}{\kern0pt}}\ \isabound{{\isasymDelta}}\ \isabound{Y}\ \isabound{Y{\isacharprime}{\kern0pt}}{\isachardot}{\kern0pt}\ \isavar{tAdm}\ \isabound{X}\ {\isasymlongrightarrow}\ \isavar{tAdm}\ \isabound{X{\isacharprime}{\kern0pt}}\ {\isasymlongrightarrow}\ \isavar{sTE}\ \isabound{{\isasymDelta}}\ \isabound{X}\ \isabound{X{\isacharprime}{\kern0pt}}\ {\isasymlongrightarrow}\ \isavar{sTE}\ {\isacharparenleft}{\kern0pt}\isavar{sExt}\ \isabound{X}\ \isabound{{\isasymDelta}}{\isacharparenright}{\kern0pt}\ \isabound{Y}\ \isabound{Y{\isacharprime}{\kern0pt}}\ {\isasymlongrightarrow}\ \isavar{sTE}\ \isabound{{\isasymDelta}}\ {\isacharparenleft}{\kern0pt}\isavar{tPi}\ \isabound{X}\ \isabound{Y}{\isacharparenright}{\kern0pt}\ {\isacharparenleft}{\kern0pt}\isavar{tPi}\ \isabound{X{\isacharprime}{\kern0pt}}\ \isabound{Y{\isacharprime}{\kern0pt}}{\isacharparenright}{\kern0pt}{\isacharparenright}{\kern0pt}\ {\isasymand}\ {\isacharparenleft}{\kern0pt}{\isasymforall}\isabound{X}\ \isabound{{\isasymDelta}}\ \isabound{y}\ \isabound{Y}{\isachardot}{\kern0pt}\ \isavar{sE}\ {\isacharparenleft}{\kern0pt}\isavar{sExt}\ \isabound{X}\ \isabound{{\isasymDelta}}{\isacharparenright}{\kern0pt}\ \isabound{y}\ \isabound{Y}\ {\isasymlongrightarrow}\ \isavar{sT}\ \isabound{{\isasymDelta}}\ {\isacharparenleft}{\kern0pt}\isavar{tPi}\ \isabound{X}\ \isabound{Y}{\isacharparenright}{\kern0pt}\ {\isasymlongrightarrow}\ \isavar{sE}\ \isabound{{\isasymDelta}}\ {\isacharparenleft}{\kern0pt}\isavar{tLam}\ \isabound{y}{\isacharparenright}{\kern0pt}\ {\isacharparenleft}{\kern0pt}\isavar{tPi}\ \isabound{X}\ \isabound{Y}{\isacharparenright}{\kern0pt}{\isacharparenright}{\kern0pt}{\isacharparenright}{\kern0pt}\ {\isasymand}\ {\isacharparenleft}{\kern0pt}{\isasymforall}\isabound{X}\ \isabound{{\isasymDelta}}\ \isabound{y}\ \isabound{y{\isacharprime}{\kern0pt}}\ \isabound{Y}{\isachardot}{\kern0pt}\ \isavar{sEE}\ {\isacharparenleft}{\kern0pt}\isavar{sExt}\ \isabound{X}\ \isabound{{\isasymDelta}}{\isacharparenright}{\kern0pt}\ \isabound{y}\ \isabound{y{\isacharprime}{\kern0pt}}\ \isabound{Y}\ {\isasymlongrightarrow}\ \isavar{sT}\ \isabound{{\isasymDelta}}\ {\isacharparenleft}{\kern0pt}\isavar{tPi}\ \isabound{X}\ \isabound{Y}{\isacharparenright}{\kern0pt}\ {\isasymlongrightarrow}\ \isavar{sEE}\ \isabound{{\isasymDelta}}\ {\isacharparenleft}{\kern0pt}\isavar{tLam}\ \isabound{y}{\isacharparenright}{\kern0pt}\ {\isacharparenleft}{\kern0pt}\isavar{tLam}\ \isabound{y{\isacharprime}{\kern0pt}}{\isacharparenright}{\kern0pt}\ {\isacharparenleft}{\kern0pt}\isavar{tPi}\ \isabound{X}\ \isabound{Y}{\isacharparenright}{\kern0pt}{\isacharparenright}{\kern0pt}\ {\isasymand}\ {\isacharparenleft}{\kern0pt}{\isasymforall}\isabound{{\isasymDelta}}\ \isabound{w}\ \isabound{X}\ \isabound{Y}\ \isabound{x}{\isachardot}{\kern0pt}\ \isavar{sE}\ \isabound{{\isasymDelta}}\ \isabound{w}\ {\isacharparenleft}{\kern0pt}\isavar{tPi}\ \isabound{X}\ \isabound{Y}{\isacharparenright}{\kern0pt}\ {\isasymlongrightarrow}\ \isavar{sE}\ \isabound{{\isasymDelta}}\ \isabound{x}\ \isabound{X}\ {\isasymlongrightarrow}\ \isavar{sT}\ \isabound{{\isasymDelta}}\ {\isacharparenleft}{\kern0pt}\isavar{stT}\ {\isacharparenleft}{\kern0pt}\isaconst{case{\isacharunderscore}{\kern0pt}nat}\ \isabound{x}\ \isavar{sVr}{\isacharparenright}{\kern0pt}\ \isabound{Y}{\isacharparenright}{\kern0pt}\ {\isasymlongrightarrow}\ \isavar{sE}\ \isabound{{\isasymDelta}}\ {\isacharparenleft}{\kern0pt}\isavar{tApp}\ \isabound{w}\ \isabound{x}{\isacharparenright}{\kern0pt}\ {\isacharparenleft}{\kern0pt}\isavar{stT}\ {\isacharparenleft}{\kern0pt}\isaconst{case{\isacharunderscore}{\kern0pt}nat}\ \isabound{x}\ \isavar{sVr}{\isacharparenright}{\kern0pt}\ \isabound{Y}{\isacharparenright}{\kern0pt}{\isacharparenright}{\kern0pt}{\isacharparenright}{\kern0pt}\ {\isasymand}\ {\isacharparenleft}{\kern0pt}{\isacharparenleft}{\kern0pt}{\isasymforall}\isabound{{\isasymDelta}}\ \isabound{w}\ \isabound{w{\isacharprime}{\kern0pt}}\ \isabound{X}\ \isabound{Y}\ \isabound{x}\ \isabound{x{\isacharprime}{\kern0pt}}{\isachardot}{\kern0pt}\ \isavar{sEE}\ \isabound{{\isasymDelta}}\ \isabound{w}\ \isabound{w{\isacharprime}{\kern0pt}}\ {\isacharparenleft}{\kern0pt}\isavar{tPi}\ \isabound{X}\ \isabound{Y}{\isacharparenright}{\kern0pt}\ {\isasymlongrightarrow}\ \isavar{sEE}\ \isabound{{\isasymDelta}}\ \isabound{x}\ \isabound{x{\isacharprime}{\kern0pt}}\ \isabound{X}\ {\isasymlongrightarrow}\ \isavar{sT}\ \isabound{{\isasymDelta}}\ {\isacharparenleft}{\kern0pt}\isavar{stT}\ {\isacharparenleft}{\kern0pt}\isaconst{case{\isacharunderscore}{\kern0pt}nat}\ \isabound{x}\ \isavar{sVr}{\isacharparenright}{\kern0pt}\ \isabound{Y}{\isacharparenright}{\kern0pt}\ {\isasymlongrightarrow}\ \isavar{sEE}\ \isabound{{\isasymDelta}}\ {\isacharparenleft}{\kern0pt}\isavar{tApp}\ \isabound{w}\ \isabound{x}{\isacharparenright}{\kern0pt}\ {\isacharparenleft}{\kern0pt}\isavar{tApp}\ \isabound{w{\isacharprime}{\kern0pt}}\ \isabound{x{\isacharprime}{\kern0pt}}{\isacharparenright}{\kern0pt}\ {\isacharparenleft}{\kern0pt}\isavar{stT}\ {\isacharparenleft}{\kern0pt}\isaconst{case{\isacharunderscore}{\kern0pt}nat}\ \isabound{x}\ \isavar{sVr}{\isacharparenright}{\kern0pt}\ \isabound{Y}{\isacharparenright}{\kern0pt}{\isacharparenright}{\kern0pt}\ {\isasymand}\ {\isacharparenleft}{\kern0pt}{\isasymforall}\isabound{{\isasymDelta}}\ \isabound{x}\ \isabound{X}\ \isabound{y}\ \isabound{Y}{\isachardot}{\kern0pt}\ \isavar{sE}\ \isabound{{\isasymDelta}}\ \isabound{x}\ \isabound{X}\ {\isasymlongrightarrow}\ \isavar{sE}\ {\isacharparenleft}{\kern0pt}\isavar{sExt}\ \isabound{X}\ \isabound{{\isasymDelta}}{\isacharparenright}{\kern0pt}\ \isabound{y}\ \isabound{Y}\ {\isasymlongrightarrow}\ \isavar{sT}\ \isabound{{\isasymDelta}}\ {\isacharparenleft}{\kern0pt}\isavar{stT}\ {\isacharparenleft}{\kern0pt}\isaconst{case{\isacharunderscore}{\kern0pt}nat}\ \isabound{x}\ \isavar{sVr}{\isacharparenright}{\kern0pt}\ \isabound{Y}{\isacharparenright}{\kern0pt}\ {\isasymlongrightarrow}\ \isavar{sEE}\ \isabound{{\isasymDelta}}\ {\isacharparenleft}{\kern0pt}\isavar{tApp}\ {\isacharparenleft}{\kern0pt}\isavar{tLam}\ \isabound{y}{\isacharparenright}{\kern0pt}\ \isabound{x}{\isacharparenright}{\kern0pt}\ {\isacharparenleft}{\kern0pt}\isavar{stO}\ {\isacharparenleft}{\kern0pt}\isaconst{case{\isacharunderscore}{\kern0pt}nat}\ \isabound{x}\ \isavar{sVr}{\isacharparenright}{\kern0pt}\ \isabound{y}{\isacharparenright}{\kern0pt}\ {\isacharparenleft}{\kern0pt}\isavar{stT}\ {\isacharparenleft}{\kern0pt}\isaconst{case{\isacharunderscore}{\kern0pt}nat}\ \isabound{x}\ \isavar{sVr}{\isacharparenright}{\kern0pt}\ \isabound{Y}{\isacharparenright}{\kern0pt}{\isacharparenright}{\kern0pt}{\isacharparenright}{\kern0pt}\ {\isasymand}\ {\isacharparenleft}{\kern0pt}{\isasymforall}\isabound{{\isasymDelta}}\ \isabound{w}\ \isabound{X}\ \isabound{Y}{\isachardot}{\kern0pt}\ \isavar{sE}\ \isabound{{\isasymDelta}}\ \isabound{w}\ {\isacharparenleft}{\kern0pt}\isavar{tPi}\ \isabound{X}\ \isabound{Y}{\isacharparenright}{\kern0pt}\ {\isasymlongrightarrow}\ \isavar{sT}\ \isabound{{\isasymDelta}}\ {\isacharparenleft}{\kern0pt}\isavar{tPi}\ \isabound{X}\ \isabound{Y}{\isacharparenright}{\kern0pt}\ {\isasymlongrightarrow}\ \isavar{sEE}\ \isabound{{\isasymDelta}}\ {\isacharparenleft}{\kern0pt}\isavar{tLam}\ {\isacharparenleft}{\kern0pt}\isavar{tApp}\ {\isacharparenleft}{\kern0pt}\isavar{stO}\ {\isacharparenleft}{\kern0pt}{\isasymlambda}\isabound{j}{\isachardot}{\kern0pt}\ \isavar{sVr}\ {\isacharparenleft}{\kern0pt}\isaconst{Suc}\ \isabound{j}{\isacharparenright}{\kern0pt}{\isacharparenright}{\kern0pt}\ \isabound{w}{\isacharparenright}{\kern0pt}\ {\isacharparenleft}{\kern0pt}\isavar{sVr}\ {\isadigit{0}}{\isacharparenright}{\kern0pt}{\isacharparenright}{\kern0pt}{\isacharparenright}{\kern0pt}\ \isabound{w}\ {\isacharparenleft}{\kern0pt}\isavar{tPi}\ \isabound{X}\ \isabound{Y}{\isacharparenright}{\kern0pt}{\isacharparenright}{\kern0pt}\ {\isasymand}\ {\isacharparenleft}{\kern0pt}{\isasymforall}\isabound{A}\ \isabound{{\isasymtau}}{\isachardot}{\kern0pt}\ \isavar{jAdm}\ \isabound{A}\ {\isasymlongrightarrow}\ \isavar{tAdm}\ {\isacharparenleft}{\kern0pt}\isavar{stT}\ \isabound{{\isasymtau}}\ {\isacharparenleft}{\kern0pt}\isavar{eT}\ \isabound{A}{\isacharparenright}{\kern0pt}{\isacharparenright}{\kern0pt}{\isacharparenright}{\kern0pt}}%
}%
\SNIP{Hybrids-Paper-Statements:thm:gmt-ufall-def-0}{%
\isakeywordONE{thm}\isamarkupfalse%
\ gmt{\isacharunderscore}{\kern0pt}ufall{\isacharunderscore}{\kern0pt}def%
\isanewline%
}%
\SNIP{Hybrids-Paper-Statements:thm:gmt-ufall-def-1}{%
\isa{\isaconst{gmt{\isacharunderscore}{\kern0pt}ufall}\ \isavar{sS}\ \isavar{sEq}\ \isavar{sMem}\ \isavar{sAll}\ \isavar{W}\ \isavar{HS}\ \isavar{ent}\ \isavar{gPi}\ \isavar{gSig}\ \isavar{gPlus}\ \isavar{gId}\ \isavar{gFin}\ \isavar{gNat}\ \isavar{gLam}\ \isavar{gApp}\ \isavar{gPair}\ \isavar{gSpl}\ \isavar{gInl}\ \isavar{gInr}\ \isavar{gCase}\ \isavar{gRefl}\ \isavar{gFinEl}\ \isavar{gFinRec}\ \isavar{gZero}\ \isavar{gSuc}\ \isavar{gRec}\ \isavar{gBase}\ \isavar{gU}\ \isavar{gUk}\ \isavar{nb}\ {\isasymequiv}\ \isaconst{gmt{\isacharunderscore}{\kern0pt}ufall{\isacharunderscore}{\kern0pt}fin}\ \isavar{sS}\ \isavar{sEq}\ \isavar{sMem}\ \isavar{sAll}\ \isavar{W}\ \isavar{HS}\ \isavar{ent}\ \isavar{gPi}\ \isavar{gSig}\ \isavar{gPlus}\ \isavar{gId}\ \isavar{gFin}\ \isavar{gNat}\ \isavar{gLam}\ \isavar{gApp}\ \isavar{gPair}\ \isavar{gSpl}\ \isavar{gInl}\ \isavar{gInr}\ \isavar{gCase}\ \isavar{gRefl}\ \isavar{gFinEl}\ \isavar{gFinRec}\ \isavar{gZero}\ \isavar{gSuc}\ \isavar{gRec}\ \isavar{gBase}\ \isavar{gU}\ \isavar{gUk}\ \isavar{nb}\ {\isasymand}\ \isaconst{gmt{\isacharunderscore}{\kern0pt}fu{\isacharunderscore}{\kern0pt}nat}\ \isavar{sS}\ \isavar{sEq}\ \isavar{sMem}\ \isavar{sAll}\ \isavar{W}\ \isavar{HS}\ \isavar{ent}\ \isavar{gPi}\ \isavar{gSig}\ \isavar{gPlus}\ \isavar{gId}\ \isavar{gFin}\ \isavar{gNat}\ \isavar{gLam}\ \isavar{gApp}\ \isavar{gPair}\ \isavar{gSpl}\ \isavar{gInl}\ \isavar{gInr}\ \isavar{gCase}\ \isavar{gRefl}\ \isavar{gFinEl}\ \isavar{gFinRec}\ \isavar{gZero}\ \isavar{gSuc}\ \isavar{gRec}\ \isavar{gBase}\ \isavar{gU}\ \isavar{gUk}\ \isavar{nb}\ {\isasymand}\ \isaconst{gml{\isacharunderscore}{\kern0pt}fnat}\ \isavar{sS}\ \isavar{sEq}\ \isavar{sMem}\ \isavar{sAll}\ \isavar{W}\ \isavar{HS}\ \isavar{ent}\ \isavar{gPi}\ \isavar{gSig}\ \isavar{gPlus}\ \isavar{gId}\ \isavar{gFin}\ \isavar{gNat}\ \isavar{gLam}\ \isavar{gApp}\ \isavar{gPair}\ \isavar{gSpl}\ \isavar{gInl}\ \isavar{gInr}\ \isavar{gCase}\ \isavar{gRefl}\ \isavar{gFinEl}\ \isavar{gFinRec}\ \isavar{gZero}\ \isavar{gSuc}\ \isavar{gRec}}%
}%
\SNIP{Hybrids-Paper-Statements:thm:gmt-fu-def-0}{%
\isakeywordONE{thm}\isamarkupfalse%
\ gmt{\isacharunderscore}{\kern0pt}fu{\isacharunderscore}{\kern0pt}def%
\isanewline%
}%
\SNIP{Hybrids-Paper-Statements:thm:gmt-fu-def-1}{%
\isa{\isaconst{gmt{\isacharunderscore}{\kern0pt}fu}\ \isavar{sS}\ \isavar{sEq}\ \isavar{sMem}\ \isavar{sAll}\ \isavar{W}\ \isavar{HS}\ \isavar{ent}\ \isavar{gPi}\ \isavar{gSig}\ \isavar{gPlus}\ \isavar{gId}\ \isavar{gFin}\ \isavar{gNat}\ \isavar{gLam}\ \isavar{gApp}\ \isavar{gPair}\ \isavar{gSpl}\ \isavar{gInl}\ \isavar{gInr}\ \isavar{gCase}\ \isavar{gRefl}\ \isavar{gFinEl}\ \isavar{gFinRec}\ \isavar{gZero}\ \isavar{gSuc}\ \isavar{gRec}\ \isavar{gBase}\ \isavar{gU}\ \isavar{gUk}\ \isavar{nb}\ {\isasymequiv}\ \isaconst{gmt{\isacharunderscore}{\kern0pt}fsig}\ \isavar{sS}\ \isavar{sEq}\ \isavar{sMem}\ \isavar{sAll}\ \isavar{W}\ \isavar{HS}\ \isavar{ent}\ \isavar{gPi}\ \isavar{gSig}\ \isavar{gPlus}\ \isavar{gId}\ \isavar{gFin}\ \isavar{gNat}\ \isavar{gLam}\ \isavar{gApp}\ \isavar{gPair}\ \isavar{gSpl}\ \isavar{gInl}\ \isavar{gInr}\ \isavar{gCase}\ \isavar{gRefl}\ \isavar{gFinEl}\ \isavar{gFinRec}\ \isavar{gZero}\ \isavar{gSuc}\ \isavar{gRec}\ \isavar{gU}\ \isavar{gUk}\ {\isasymand}\ \isaconst{gmt{\isacharunderscore}{\kern0pt}fu{\isacharunderscore}{\kern0pt}axioms}\ \isavar{sS}\ \isavar{sMem}\ \isavar{W}\ \isavar{ent}\ \isavar{gPi}\ \isavar{gSig}\ \isavar{gPlus}\ \isavar{gId}\ \isavar{gFin}\ \isavar{gBase}\ \isavar{gU}\ \isavar{gUk}\ \isavar{nb}}%
}%
\SNIP{Hybrids-Paper-Statements:thm:gmt-fu-axioms-def-0}{%
\isakeywordONE{thm}\isamarkupfalse%
\ gmt{\isacharunderscore}{\kern0pt}fu{\isacharunderscore}{\kern0pt}axioms{\isacharunderscore}{\kern0pt}def%
\isanewline%
}%
\SNIP{Hybrids-Paper-Statements:thm:gmt-fu-axioms-def-1}{%
\isa{\isaconst{gmt{\isacharunderscore}{\kern0pt}fu{\isacharunderscore}{\kern0pt}axioms}\ \isavar{sS}\ \isavar{sMem}\ \isavar{W}\ \isavar{ent}\ \isavar{gPi}\ \isavar{gSig}\ \isavar{gPlus}\ \isavar{gId}\ \isavar{gFin}\ \isavar{gBase}\ \isavar{gU}\ \isavar{gUk}\ \isavar{nb}\ {\isasymequiv}\ {\isacharparenleft}{\kern0pt}{\isacharparenleft}{\kern0pt}{\isacharparenleft}{\kern0pt}{\isasymforall}\isabound{l}\ \isabound{{\isasymDelta}}{\isachardot}{\kern0pt}\ \isaconst{enat}\ \isabound{l}\ {\isacharless}{\kern0pt}\ \isavar{nb}\ {\isasymlongrightarrow}\ \isaconst{wfcW}\ \isavar{W}\ \isabound{{\isasymDelta}}\ {\isasymlongrightarrow}\ {\isacharparenleft}{\kern0pt}{\isasymforall}\isabound{{\isasymphi}}{\isachardot}{\kern0pt}\ \isavar{ent}\ \isavar{gBase}\ \isabound{{\isasymphi}}\ {\isasymlongrightarrow}\ \isavar{ent}\ \isabound{{\isasymDelta}}\ \isabound{{\isasymphi}}{\isacharparenright}{\kern0pt}\ {\isasymlongrightarrow}\ \isavar{ent}\ \isabound{{\isasymDelta}}\ {\isacharparenleft}{\kern0pt}\isavar{sS}\ {\isacharparenleft}{\kern0pt}\isavar{gUk}\ \isabound{l}\ \isavar{gU}{\isacharparenright}{\kern0pt}{\isacharparenright}{\kern0pt}{\isacharparenright}{\kern0pt}\ {\isasymand}\ {\isacharparenleft}{\kern0pt}{\isasymforall}\isabound{l}\ \isabound{{\isasymDelta}}\ \isabound{a}\ \isabound{b}{\isachardot}{\kern0pt}\ \isaconst{enat}\ \isabound{l}\ {\isacharless}{\kern0pt}\ \isavar{nb}\ {\isasymlongrightarrow}\ \isaconst{wfcW}\ \isavar{W}\ \isabound{{\isasymDelta}}\ {\isasymlongrightarrow}\ {\isacharparenleft}{\kern0pt}{\isasymforall}\isabound{{\isasymphi}}{\isachardot}{\kern0pt}\ \isavar{ent}\ \isavar{gBase}\ \isabound{{\isasymphi}}\ {\isasymlongrightarrow}\ \isavar{ent}\ \isabound{{\isasymDelta}}\ \isabound{{\isasymphi}}{\isacharparenright}{\kern0pt}\ {\isasymlongrightarrow}\ \isavar{ent}\ \isabound{{\isasymDelta}}\ {\isacharparenleft}{\kern0pt}\isavar{sMem}\ \isabound{a}\ {\isacharparenleft}{\kern0pt}\isavar{gUk}\ \isabound{l}\ \isavar{gU}{\isacharparenright}{\kern0pt}{\isacharparenright}{\kern0pt}\ {\isasymlongrightarrow}\ \isavar{W}\ \isabound{b}\ {\isasymlongrightarrow}\ {\isacharparenleft}{\kern0pt}{\isasymforall}\isabound{{\isasymDelta}{\isacharprime}{\kern0pt}}\ \isabound{x}{\isachardot}{\kern0pt}\ \isaconst{wfcW}\ \isavar{W}\ \isabound{{\isasymDelta}{\isacharprime}{\kern0pt}}\ {\isasymlongrightarrow}\ {\isacharparenleft}{\kern0pt}{\isasymforall}\isabound{{\isasymphi}}{\isachardot}{\kern0pt}\ \isavar{ent}\ \isabound{{\isasymDelta}}\ \isabound{{\isasymphi}}\ {\isasymlongrightarrow}\ \isavar{ent}\ \isabound{{\isasymDelta}{\isacharprime}{\kern0pt}}\ \isabound{{\isasymphi}}{\isacharparenright}{\kern0pt}\ {\isasymlongrightarrow}\ \isavar{ent}\ \isabound{{\isasymDelta}{\isacharprime}{\kern0pt}}\ {\isacharparenleft}{\kern0pt}\isavar{sS}\ \isabound{x}{\isacharparenright}{\kern0pt}\ {\isasymlongrightarrow}\ \isavar{ent}\ \isabound{{\isasymDelta}{\isacharprime}{\kern0pt}}\ {\isacharparenleft}{\kern0pt}\isavar{sMem}\ \isabound{x}\ \isabound{a}{\isacharparenright}{\kern0pt}\ {\isasymlongrightarrow}\ \isavar{ent}\ \isabound{{\isasymDelta}{\isacharprime}{\kern0pt}}\ {\isacharparenleft}{\kern0pt}\isavar{sMem}\ {\isacharparenleft}{\kern0pt}\isaconst{rga{\isachardot}{\kern0pt}bsub}\ \isabound{x}\ \isabound{b}{\isacharparenright}{\kern0pt}\ {\isacharparenleft}{\kern0pt}\isavar{gUk}\ \isabound{l}\ \isavar{gU}{\isacharparenright}{\kern0pt}{\isacharparenright}{\kern0pt}{\isacharparenright}{\kern0pt}\ {\isasymlongrightarrow}\ \isavar{ent}\ \isabound{{\isasymDelta}}\ {\isacharparenleft}{\kern0pt}\isavar{sMem}\ {\isacharparenleft}{\kern0pt}\isavar{gPi}\ \isabound{a}\ \isabound{b}{\isacharparenright}{\kern0pt}\ {\isacharparenleft}{\kern0pt}\isavar{gUk}\ \isabound{l}\ \isavar{gU}{\isacharparenright}{\kern0pt}{\isacharparenright}{\kern0pt}{\isacharparenright}{\kern0pt}{\isacharparenright}{\kern0pt}\ {\isasymand}\ {\isacharparenleft}{\kern0pt}{\isasymforall}\isabound{l}\ \isabound{{\isasymDelta}}\ \isabound{a}\ \isabound{b}{\isachardot}{\kern0pt}\ \isaconst{enat}\ \isabound{l}\ {\isacharless}{\kern0pt}\ \isavar{nb}\ {\isasymlongrightarrow}\ \isaconst{wfcW}\ \isavar{W}\ \isabound{{\isasymDelta}}\ {\isasymlongrightarrow}\ {\isacharparenleft}{\kern0pt}{\isasymforall}\isabound{{\isasymphi}}{\isachardot}{\kern0pt}\ \isavar{ent}\ \isavar{gBase}\ \isabound{{\isasymphi}}\ {\isasymlongrightarrow}\ \isavar{ent}\ \isabound{{\isasymDelta}}\ \isabound{{\isasymphi}}{\isacharparenright}{\kern0pt}\ {\isasymlongrightarrow}\ \isavar{ent}\ \isabound{{\isasymDelta}}\ {\isacharparenleft}{\kern0pt}\isavar{sMem}\ \isabound{a}\ {\isacharparenleft}{\kern0pt}\isavar{gUk}\ \isabound{l}\ \isavar{gU}{\isacharparenright}{\kern0pt}{\isacharparenright}{\kern0pt}\ {\isasymlongrightarrow}\ \isavar{W}\ \isabound{b}\ {\isasymlongrightarrow}\ {\isacharparenleft}{\kern0pt}{\isasymforall}\isabound{{\isasymDelta}{\isacharprime}{\kern0pt}}\ \isabound{x}{\isachardot}{\kern0pt}\ \isaconst{wfcW}\ \isavar{W}\ \isabound{{\isasymDelta}{\isacharprime}{\kern0pt}}\ {\isasymlongrightarrow}\ {\isacharparenleft}{\kern0pt}{\isasymforall}\isabound{{\isasymphi}}{\isachardot}{\kern0pt}\ \isavar{ent}\ \isabound{{\isasymDelta}}\ \isabound{{\isasymphi}}\ {\isasymlongrightarrow}\ \isavar{ent}\ \isabound{{\isasymDelta}{\isacharprime}{\kern0pt}}\ \isabound{{\isasymphi}}{\isacharparenright}{\kern0pt}\ {\isasymlongrightarrow}\ \isavar{ent}\ \isabound{{\isasymDelta}{\isacharprime}{\kern0pt}}\ {\isacharparenleft}{\kern0pt}\isavar{sS}\ \isabound{x}{\isacharparenright}{\kern0pt}\ {\isasymlongrightarrow}\ \isavar{ent}\ \isabound{{\isasymDelta}{\isacharprime}{\kern0pt}}\ {\isacharparenleft}{\kern0pt}\isavar{sMem}\ \isabound{x}\ \isabound{a}{\isacharparenright}{\kern0pt}\ {\isasymlongrightarrow}\ \isavar{ent}\ \isabound{{\isasymDelta}{\isacharprime}{\kern0pt}}\ {\isacharparenleft}{\kern0pt}\isavar{sMem}\ {\isacharparenleft}{\kern0pt}\isaconst{rga{\isachardot}{\kern0pt}bsub}\ \isabound{x}\ \isabound{b}{\isacharparenright}{\kern0pt}\ {\isacharparenleft}{\kern0pt}\isavar{gUk}\ \isabound{l}\ \isavar{gU}{\isacharparenright}{\kern0pt}{\isacharparenright}{\kern0pt}{\isacharparenright}{\kern0pt}\ {\isasymlongrightarrow}\ \isavar{ent}\ \isabound{{\isasymDelta}}\ {\isacharparenleft}{\kern0pt}\isavar{sMem}\ {\isacharparenleft}{\kern0pt}\isavar{gSig}\ \isabound{a}\ \isabound{b}{\isacharparenright}{\kern0pt}\ {\isacharparenleft}{\kern0pt}\isavar{gUk}\ \isabound{l}\ \isavar{gU}{\isacharparenright}{\kern0pt}{\isacharparenright}{\kern0pt}{\isacharparenright}{\kern0pt}\ {\isasymand}\ {\isacharparenleft}{\kern0pt}{\isasymforall}\isabound{l}\ \isabound{{\isasymDelta}}\ \isabound{a}\ \isabound{b}{\isachardot}{\kern0pt}\ \isaconst{enat}\ \isabound{l}\ {\isacharless}{\kern0pt}\ \isavar{nb}\ {\isasymlongrightarrow}\ \isaconst{wfcW}\ \isavar{W}\ \isabound{{\isasymDelta}}\ {\isasymlongrightarrow}\ {\isacharparenleft}{\kern0pt}{\isasymforall}\isabound{{\isasymphi}}{\isachardot}{\kern0pt}\ \isavar{ent}\ \isavar{gBase}\ \isabound{{\isasymphi}}\ {\isasymlongrightarrow}\ \isavar{ent}\ \isabound{{\isasymDelta}}\ \isabound{{\isasymphi}}{\isacharparenright}{\kern0pt}\ {\isasymlongrightarrow}\ \isavar{ent}\ \isabound{{\isasymDelta}}\ {\isacharparenleft}{\kern0pt}\isavar{sMem}\ \isabound{a}\ {\isacharparenleft}{\kern0pt}\isavar{gUk}\ \isabound{l}\ \isavar{gU}{\isacharparenright}{\kern0pt}{\isacharparenright}{\kern0pt}\ {\isasymlongrightarrow}\ \isavar{ent}\ \isabound{{\isasymDelta}}\ {\isacharparenleft}{\kern0pt}\isavar{sMem}\ \isabound{b}\ {\isacharparenleft}{\kern0pt}\isavar{gUk}\ \isabound{l}\ \isavar{gU}{\isacharparenright}{\kern0pt}{\isacharparenright}{\kern0pt}\ {\isasymlongrightarrow}\ \isavar{ent}\ \isabound{{\isasymDelta}}\ {\isacharparenleft}{\kern0pt}\isavar{sMem}\ {\isacharparenleft}{\kern0pt}\isavar{gPlus}\ \isabound{a}\ \isabound{b}{\isacharparenright}{\kern0pt}\ {\isacharparenleft}{\kern0pt}\isavar{gUk}\ \isabound{l}\ \isavar{gU}{\isacharparenright}{\kern0pt}{\isacharparenright}{\kern0pt}{\isacharparenright}{\kern0pt}{\isacharparenright}{\kern0pt}\ {\isasymand}\ {\isacharparenleft}{\kern0pt}{\isacharparenleft}{\kern0pt}{\isasymforall}\isabound{l}\ \isabound{{\isasymDelta}}\ \isabound{a}\ \isabound{x}\ \isabound{y}{\isachardot}{\kern0pt}\ \isaconst{enat}\ \isabound{l}\ {\isacharless}{\kern0pt}\ \isavar{nb}\ {\isasymlongrightarrow}\ \isaconst{wfcW}\ \isavar{W}\ \isabound{{\isasymDelta}}\ {\isasymlongrightarrow}\ {\isacharparenleft}{\kern0pt}{\isasymforall}\isabound{{\isasymphi}}{\isachardot}{\kern0pt}\ \isavar{ent}\ \isavar{gBase}\ \isabound{{\isasymphi}}\ {\isasymlongrightarrow}\ \isavar{ent}\ \isabound{{\isasymDelta}}\ \isabound{{\isasymphi}}{\isacharparenright}{\kern0pt}\ {\isasymlongrightarrow}\ \isavar{ent}\ \isabound{{\isasymDelta}}\ {\isacharparenleft}{\kern0pt}\isavar{sMem}\ \isabound{a}\ {\isacharparenleft}{\kern0pt}\isavar{gUk}\ \isabound{l}\ \isavar{gU}{\isacharparenright}{\kern0pt}{\isacharparenright}{\kern0pt}\ {\isasymlongrightarrow}\ \isavar{ent}\ \isabound{{\isasymDelta}}\ {\isacharparenleft}{\kern0pt}\isavar{sMem}\ \isabound{x}\ \isabound{a}{\isacharparenright}{\kern0pt}\ {\isasymlongrightarrow}\ \isavar{ent}\ \isabound{{\isasymDelta}}\ {\isacharparenleft}{\kern0pt}\isavar{sMem}\ \isabound{y}\ \isabound{a}{\isacharparenright}{\kern0pt}\ {\isasymlongrightarrow}\ \isavar{ent}\ \isabound{{\isasymDelta}}\ {\isacharparenleft}{\kern0pt}\isavar{sMem}\ {\isacharparenleft}{\kern0pt}\isavar{gId}\ \isabound{a}\ \isabound{x}\ \isabound{y}{\isacharparenright}{\kern0pt}\ {\isacharparenleft}{\kern0pt}\isavar{gUk}\ \isabound{l}\ \isavar{gU}{\isacharparenright}{\kern0pt}{\isacharparenright}{\kern0pt}{\isacharparenright}{\kern0pt}\ {\isasymand}\ {\isacharparenleft}{\kern0pt}{\isasymforall}\isabound{l}\ \isabound{{\isasymDelta}}\ \isabound{k}{\isachardot}{\kern0pt}\ \isaconst{enat}\ \isabound{l}\ {\isacharless}{\kern0pt}\ \isavar{nb}\ {\isasymlongrightarrow}\ \isaconst{wfcW}\ \isavar{W}\ \isabound{{\isasymDelta}}\ {\isasymlongrightarrow}\ {\isacharparenleft}{\kern0pt}{\isasymforall}\isabound{{\isasymphi}}{\isachardot}{\kern0pt}\ \isavar{ent}\ \isavar{gBase}\ \isabound{{\isasymphi}}\ {\isasymlongrightarrow}\ \isavar{ent}\ \isabound{{\isasymDelta}}\ \isabound{{\isasymphi}}{\isacharparenright}{\kern0pt}\ {\isasymlongrightarrow}\ \isavar{ent}\ \isabound{{\isasymDelta}}\ {\isacharparenleft}{\kern0pt}\isavar{sMem}\ {\isacharparenleft}{\kern0pt}\isavar{gFin}\ \isabound{k}{\isacharparenright}{\kern0pt}\ {\isacharparenleft}{\kern0pt}\isavar{gUk}\ \isabound{l}\ \isavar{gU}{\isacharparenright}{\kern0pt}{\isacharparenright}{\kern0pt}{\isacharparenright}{\kern0pt}{\isacharparenright}{\kern0pt}\ {\isasymand}\ {\isacharparenleft}{\kern0pt}{\isasymforall}\isabound{l{\isacharprime}{\kern0pt}}\ \isabound{l}\ \isabound{{\isasymDelta}}{\isachardot}{\kern0pt}\ \isabound{l{\isacharprime}{\kern0pt}}\ {\isacharless}{\kern0pt}\ \isabound{l}\ {\isasymlongrightarrow}\ \isaconst{enat}\ \isabound{l}\ {\isacharless}{\kern0pt}\ \isavar{nb}\ {\isasymlongrightarrow}\ \isaconst{wfcW}\ \isavar{W}\ \isabound{{\isasymDelta}}\ {\isasymlongrightarrow}\ {\isacharparenleft}{\kern0pt}{\isasymforall}\isabound{{\isasymphi}}{\isachardot}{\kern0pt}\ \isavar{ent}\ \isavar{gBase}\ \isabound{{\isasymphi}}\ {\isasymlongrightarrow}\ \isavar{ent}\ \isabound{{\isasymDelta}}\ \isabound{{\isasymphi}}{\isacharparenright}{\kern0pt}\ {\isasymlongrightarrow}\ \isavar{ent}\ \isabound{{\isasymDelta}}\ {\isacharparenleft}{\kern0pt}\isavar{sMem}\ {\isacharparenleft}{\kern0pt}\isavar{gUk}\ \isabound{l{\isacharprime}{\kern0pt}}\ \isavar{gU}{\isacharparenright}{\kern0pt}\ {\isacharparenleft}{\kern0pt}\isavar{gUk}\ \isabound{l}\ \isavar{gU}{\isacharparenright}{\kern0pt}{\isacharparenright}{\kern0pt}{\isacharparenright}{\kern0pt}\ {\isasymand}\ {\isacharparenleft}{\kern0pt}{\isasymforall}\isabound{l{\isacharprime}{\kern0pt}}\ \isabound{l}\ \isabound{{\isasymDelta}}\ \isabound{a}{\isachardot}{\kern0pt}\ \isabound{l{\isacharprime}{\kern0pt}}\ {\isacharless}{\kern0pt}\ \isabound{l}\ {\isasymlongrightarrow}\ \isaconst{enat}\ \isabound{l}\ {\isacharless}{\kern0pt}\ \isavar{nb}\ {\isasymlongrightarrow}\ \isaconst{wfcW}\ \isavar{W}\ \isabound{{\isasymDelta}}\ {\isasymlongrightarrow}\ {\isacharparenleft}{\kern0pt}{\isasymforall}\isabound{{\isasymphi}}{\isachardot}{\kern0pt}\ \isavar{ent}\ \isavar{gBase}\ \isabound{{\isasymphi}}\ {\isasymlongrightarrow}\ \isavar{ent}\ \isabound{{\isasymDelta}}\ \isabound{{\isasymphi}}{\isacharparenright}{\kern0pt}\ {\isasymlongrightarrow}\ \isavar{ent}\ \isabound{{\isasymDelta}}\ {\isacharparenleft}{\kern0pt}\isavar{sMem}\ \isabound{a}\ {\isacharparenleft}{\kern0pt}\isavar{gUk}\ \isabound{l{\isacharprime}{\kern0pt}}\ \isavar{gU}{\isacharparenright}{\kern0pt}{\isacharparenright}{\kern0pt}\ {\isasymlongrightarrow}\ \isavar{ent}\ \isabound{{\isasymDelta}}\ {\isacharparenleft}{\kern0pt}\isavar{sMem}\ \isabound{a}\ {\isacharparenleft}{\kern0pt}\isavar{gUk}\ \isabound{l}\ \isavar{gU}{\isacharparenright}{\kern0pt}{\isacharparenright}{\kern0pt}{\isacharparenright}{\kern0pt}}%
}%
\SNIP{Hybrids-Paper-Statements:thm:gmt-ufall-fin-def-0}{%
\isakeywordONE{thm}\isamarkupfalse%
\ gmt{\isacharunderscore}{\kern0pt}ufall{\isacharunderscore}{\kern0pt}fin{\isacharunderscore}{\kern0pt}def%
\isanewline%
}%
\SNIP{Hybrids-Paper-Statements:thm:gmt-ufall-fin-def-1}{%
\isa{\isaconst{gmt{\isacharunderscore}{\kern0pt}ufall{\isacharunderscore}{\kern0pt}fin}\ \isavar{sS}\ \isavar{sEq}\ \isavar{sMem}\ \isavar{sAll}\ \isavar{W}\ \isavar{HS}\ \isavar{ent}\ \isavar{gPi}\ \isavar{gSig}\ \isavar{gPlus}\ \isavar{gId}\ \isavar{gFin}\ \isavar{gNat}\ \isavar{gLam}\ \isavar{gApp}\ \isavar{gPair}\ \isavar{gSpl}\ \isavar{gInl}\ \isavar{gInr}\ \isavar{gCase}\ \isavar{gRefl}\ \isavar{gFinEl}\ \isavar{gFinRec}\ \isavar{gZero}\ \isavar{gSuc}\ \isavar{gRec}\ \isavar{gBase}\ \isavar{gU}\ \isavar{gUk}\ \isavar{nb}\ {\isasymequiv}\ {\isacharparenleft}{\kern0pt}\isaconst{gmt{\isacharunderscore}{\kern0pt}fu}\ \isavar{sS}\ \isavar{sEq}\ \isavar{sMem}\ \isavar{sAll}\ \isavar{W}\ \isavar{HS}\ \isavar{ent}\ \isavar{gPi}\ \isavar{gSig}\ \isavar{gPlus}\ \isavar{gId}\ \isavar{gFin}\ \isavar{gNat}\ \isavar{gLam}\ \isavar{gApp}\ \isavar{gPair}\ \isavar{gSpl}\ \isavar{gInl}\ \isavar{gInr}\ \isavar{gCase}\ \isavar{gRefl}\ \isavar{gFinEl}\ \isavar{gFinRec}\ \isavar{gZero}\ \isavar{gSuc}\ \isavar{gRec}\ \isavar{gBase}\ \isavar{gU}\ \isavar{gUk}\ \isavar{nb}\ {\isasymand}\ \isaconst{gml{\isacharunderscore}{\kern0pt}fpi}\ \isavar{sS}\ \isavar{sEq}\ \isavar{sMem}\ \isavar{sAll}\ \isavar{W}\ \isavar{HS}\ \isavar{ent}\ \isavar{gPi}\ \isavar{gSig}\ \isavar{gPlus}\ \isavar{gId}\ \isavar{gFin}\ \isavar{gNat}\ \isavar{gLam}\ \isavar{gApp}\ \isavar{gPair}\ \isavar{gSpl}\ \isavar{gInl}\ \isavar{gInr}\ \isavar{gCase}\ \isavar{gRefl}\ \isavar{gFinEl}\ \isavar{gFinRec}\ \isavar{gZero}\ \isavar{gSuc}\ \isavar{gRec}\ {\isasymand}\ \isaconst{gml{\isacharunderscore}{\kern0pt}fsg}\ \isavar{sS}\ \isavar{sEq}\ \isavar{sMem}\ \isavar{sAll}\ \isavar{W}\ \isavar{HS}\ \isavar{ent}\ \isavar{gPi}\ \isavar{gSig}\ \isavar{gPlus}\ \isavar{gId}\ \isavar{gFin}\ \isavar{gNat}\ \isavar{gLam}\ \isavar{gApp}\ \isavar{gPair}\ \isavar{gSpl}\ \isavar{gInl}\ \isavar{gInr}\ \isavar{gCase}\ \isavar{gRefl}\ \isavar{gFinEl}\ \isavar{gFinRec}\ \isavar{gZero}\ \isavar{gSuc}\ \isavar{gRec}{\isacharparenright}{\kern0pt}\ {\isasymand}\ \isaconst{gml{\isacharunderscore}{\kern0pt}fpl}\ \isavar{sS}\ \isavar{sEq}\ \isavar{sMem}\ \isavar{sAll}\ \isavar{W}\ \isavar{HS}\ \isavar{ent}\ \isavar{gPi}\ \isavar{gSig}\ \isavar{gPlus}\ \isavar{gId}\ \isavar{gFin}\ \isavar{gNat}\ \isavar{gLam}\ \isavar{gApp}\ \isavar{gPair}\ \isavar{gSpl}\ \isavar{gInl}\ \isavar{gInr}\ \isavar{gCase}\ \isavar{gRefl}\ \isavar{gFinEl}\ \isavar{gFinRec}\ \isavar{gZero}\ \isavar{gSuc}\ \isavar{gRec}\ {\isasymand}\ \isaconst{gml{\isacharunderscore}{\kern0pt}fid}\ \isavar{sS}\ \isavar{sEq}\ \isavar{sMem}\ \isavar{sAll}\ \isavar{W}\ \isavar{HS}\ \isavar{ent}\ \isavar{gPi}\ \isavar{gSig}\ \isavar{gPlus}\ \isavar{gId}\ \isavar{gFin}\ \isavar{gNat}\ \isavar{gLam}\ \isavar{gApp}\ \isavar{gPair}\ \isavar{gSpl}\ \isavar{gInl}\ \isavar{gInr}\ \isavar{gCase}\ \isavar{gRefl}\ \isavar{gFinEl}\ \isavar{gFinRec}\ \isavar{gZero}\ \isavar{gSuc}\ \isavar{gRec}\ {\isasymand}\ \isaconst{gml{\isacharunderscore}{\kern0pt}ffin}\ \isavar{sS}\ \isavar{sEq}\ \isavar{sMem}\ \isavar{sAll}\ \isavar{W}\ \isavar{HS}\ \isavar{ent}\ \isavar{gPi}\ \isavar{gSig}\ \isavar{gPlus}\ \isavar{gId}\ \isavar{gFin}\ \isavar{gNat}\ \isavar{gLam}\ \isavar{gApp}\ \isavar{gPair}\ \isavar{gSpl}\ \isavar{gInl}\ \isavar{gInr}\ \isavar{gCase}\ \isavar{gRefl}\ \isavar{gFinEl}\ \isavar{gFinRec}\ \isavar{gZero}\ \isavar{gSuc}\ \isavar{gRec}}%
}%
\SNIP{Hybrids-Paper-Statements:thm:gzw-foundA-def-0}{%
\isakeywordONE{thm}\isamarkupfalse%
\ gzw{\isacharunderscore}{\kern0pt}foundA{\isacharunderscore}{\kern0pt}def%
\isanewline%
}%
\SNIP{Hybrids-Paper-Statements:thm:gzw-foundA-def-1}{%
\isa{\isaconst{gzw{\isacharunderscore}{\kern0pt}foundA}\ \isavar{mem}\ \isavar{memp}\ \isavar{mpair}\ \isavar{muni}\ \isavar{mpow}\ \isavar{mrep}\ \isavar{msep}\ \isavar{momg}\ \isavar{mch}\ \isavar{gzh}\ \isavar{gzv}\ {\isasymequiv}\ \isaconst{gzf{\isacharunderscore}{\kern0pt}evalA}\ \isavar{mem}\ \isavar{memp}\ \isavar{mpair}\ \isavar{muni}\ \isavar{mpow}\ \isavar{mrep}\ \isavar{msep}\ \isavar{momg}\ \isavar{mch}\ \isavar{gzh}\ \isavar{gzv}\ {\isasymand}\ \isaconst{gzw{\isacharunderscore}{\kern0pt}foundA{\isacharunderscore}{\kern0pt}axioms}\ \isavar{mem}\ \isavar{gzv}}%
}%
\SNIP{Hybrids-Paper-Statements:thm:gzw-foundA-axioms-def-0}{%
\isakeywordONE{thm}\isamarkupfalse%
\ gzw{\isacharunderscore}{\kern0pt}foundA{\isacharunderscore}{\kern0pt}axioms{\isacharunderscore}{\kern0pt}def%
\isanewline%
}%
\SNIP{Hybrids-Paper-Statements:thm:gzw-foundA-axioms-def-1}{%
\isa{\isaconst{gzw{\isacharunderscore}{\kern0pt}foundA{\isacharunderscore}{\kern0pt}axioms}\ \isavar{mem}\ \isavar{gzv}\ {\isasymequiv}\ {\isasymforall}\isabound{k}\ \isabound{f}\ \isabound{{\isasymrho}}\ \isabound{x}{\isachardot}{\kern0pt}\ {\isasymnot}\ \isaconst{free}\ \isabound{k}\ \isabound{f}\ {\isasymlongrightarrow}\ {\isacharparenleft}{\kern0pt}{\isasymforall}\isabound{x}{\isachardot}{\kern0pt}\ {\isacharparenleft}{\kern0pt}{\isasymforall}\isabound{y}{\isachardot}{\kern0pt}\ \isavar{mem}\ \isabound{y}\ \isabound{x}\ {\isasymlongrightarrow}\ \isavar{gzv}\ {\isacharparenleft}{\kern0pt}\isabound{{\isasymrho}}{\isacharparenleft}{\kern0pt}\isabound{k}\ {\isacharcolon}{\kern0pt}{\isacharequal}{\kern0pt}\ \isaconst{VS}\ \isabound{y}{\isacharparenright}{\kern0pt}{\isacharparenright}{\kern0pt}\ {\isacharparenleft}{\kern0pt}\isaconst{rga{\isachardot}{\kern0pt}trmApp}\ \isabound{f}\ {\isacharparenleft}{\kern0pt}\isaconst{trmVar}\ \isabound{k}{\isacharparenright}{\kern0pt}{\isacharparenright}{\kern0pt}\ {\isacharparenleft}{\kern0pt}\isaconst{VN}\ {\isasymlbrace}\isaconst{True}{\isasymrbrace}{\isacharparenright}{\kern0pt}{\isacharparenright}{\kern0pt}\ {\isasymlongrightarrow}\ \isavar{gzv}\ {\isacharparenleft}{\kern0pt}\isabound{{\isasymrho}}{\isacharparenleft}{\kern0pt}\isabound{k}\ {\isacharcolon}{\kern0pt}{\isacharequal}{\kern0pt}\ \isaconst{VS}\ \isabound{x}{\isacharparenright}{\kern0pt}{\isacharparenright}{\kern0pt}\ {\isacharparenleft}{\kern0pt}\isaconst{rga{\isachardot}{\kern0pt}trmApp}\ \isabound{f}\ {\isacharparenleft}{\kern0pt}\isaconst{trmVar}\ \isabound{k}{\isacharparenright}{\kern0pt}{\isacharparenright}{\kern0pt}\ {\isacharparenleft}{\kern0pt}\isaconst{VN}\ {\isasymlbrace}\isaconst{True}{\isasymrbrace}{\isacharparenright}{\kern0pt}{\isacharparenright}{\kern0pt}\ {\isasymlongrightarrow}\ \isavar{gzv}\ {\isacharparenleft}{\kern0pt}\isabound{{\isasymrho}}{\isacharparenleft}{\kern0pt}\isabound{k}\ {\isacharcolon}{\kern0pt}{\isacharequal}{\kern0pt}\ \isaconst{VS}\ \isabound{x}{\isacharparenright}{\kern0pt}{\isacharparenright}{\kern0pt}\ {\isacharparenleft}{\kern0pt}\isaconst{rga{\isachardot}{\kern0pt}trmApp}\ \isabound{f}\ {\isacharparenleft}{\kern0pt}\isaconst{trmVar}\ \isabound{k}{\isacharparenright}{\kern0pt}{\isacharparenright}{\kern0pt}\ {\isacharparenleft}{\kern0pt}\isaconst{VN}\ {\isasymlbrace}\isaconst{True}{\isasymrbrace}{\isacharparenright}{\kern0pt}}%
}%
\SNIP{Hybrids-Paper-Statements:thm:gmt-otow-def-0}{%
\isakeywordONE{thm}\isamarkupfalse%
\ gmt{\isacharunderscore}{\kern0pt}otow{\isacharunderscore}{\kern0pt}def%
\isanewline%
}%
\SNIP{Hybrids-Paper-Statements:thm:gmt-otow-def-1}{%
\isa{\isaconst{gmt{\isacharunderscore}{\kern0pt}otow}\ \isavar{sS}\ \isavar{sEq}\ \isavar{sMem}\ \isavar{sAll}\ \isavar{W}\ \isavar{HS}\ \isavar{ent}\ \isavar{sEmp}\ \isavar{sPair}\ \isavar{sUni}\ \isavar{sPow}\ \isavar{sSep}\ \isavar{sRep}\ \isavar{sOmg}\ \isavar{n}\ \isavar{Ub}\ \isavar{{\isasymDelta}{\isadigit{0}}{\isachardot}{\kern0pt}{\isadigit{0}}}\ {\isasymequiv}\ \isaconst{gml{\isacharunderscore}{\kern0pt}nat}\ \isavar{sS}\ \isavar{sEq}\ \isavar{sMem}\ \isavar{sAll}\ \isavar{W}\ \isavar{HS}\ \isavar{ent}\ \isavar{sEmp}\ \isavar{sPair}\ \isavar{sUni}\ \isavar{sPow}\ \isavar{sSep}\ \isavar{sRep}\ \isavar{sOmg}\ {\isasymand}\ \isaconst{gmt{\isacharunderscore}{\kern0pt}otowF}\ \isavar{sS}\ \isavar{sEq}\ \isavar{sMem}\ \isavar{sAll}\ \isavar{W}\ \isavar{HS}\ \isavar{ent}\ \isavar{sEmp}\ \isavar{sPair}\ \isavar{sUni}\ \isavar{sPow}\ \isavar{sSep}\ \isavar{sRep}\ \isavar{n}\ \isavar{Ub}\ \isavar{{\isasymDelta}{\isadigit{0}}{\isachardot}{\kern0pt}{\isadigit{0}}}}%
}%
\SNIP{Hybrids-Paper-Statements:thm:gmt-otowF-def-0}{%
\isakeywordONE{thm}\isamarkupfalse%
\ gmt{\isacharunderscore}{\kern0pt}otowF{\isacharunderscore}{\kern0pt}def%
\isanewline%
}%
\SNIP{Hybrids-Paper-Statements:thm:gmt-otowF-def-1}{%
\isa{\isaconst{gmt{\isacharunderscore}{\kern0pt}otowF}\ \isavar{sS}\ \isavar{sEq}\ \isavar{sMem}\ \isavar{sAll}\ \isavar{W}\ \isavar{HS}\ \isavar{ent}\ \isavar{sEmp}\ \isavar{sPair}\ \isavar{sUni}\ \isavar{sPow}\ \isavar{sSep}\ \isavar{sRep}\ \isavar{n}\ \isavar{Ub}\ \isavar{{\isasymDelta}{\isadigit{0}}{\isachardot}{\kern0pt}{\isadigit{0}}}\ {\isasymequiv}\ \isaconst{gml{\isacharunderscore}{\kern0pt}pib}\ \isavar{sS}\ \isavar{sEq}\ \isavar{sMem}\ \isavar{sAll}\ \isavar{W}\ \isavar{HS}\ \isavar{ent}\ \isavar{sEmp}\ \isavar{sPair}\ \isavar{sUni}\ \isavar{sPow}\ \isavar{sSep}\ \isavar{sRep}\ {\isasymand}\ \isaconst{gmt{\isacharunderscore}{\kern0pt}otowF{\isacharunderscore}{\kern0pt}axioms}\ \isavar{sS}\ \isavar{sEq}\ \isavar{sMem}\ \isavar{sAll}\ \isavar{W}\ \isavar{ent}\ \isavar{n}\ \isavar{Ub}\ \isavar{{\isasymDelta}{\isadigit{0}}{\isachardot}{\kern0pt}{\isadigit{0}}}}%
}%
\SNIP{Hybrids-Paper-Statements:thm:gmt-otowF-axioms-def-0}{%
\isakeywordONE{thm}\isamarkupfalse%
\ gmt{\isacharunderscore}{\kern0pt}otowF{\isacharunderscore}{\kern0pt}axioms{\isacharunderscore}{\kern0pt}def%
\isanewline%
}%
\SNIP{Hybrids-Paper-Statements:thm:gmt-otowF-axioms-def-1}{%
\isa{\isaconst{gmt{\isacharunderscore}{\kern0pt}otowF{\isacharunderscore}{\kern0pt}axioms}\ \isavar{sS}\ \isavar{sEq}\ \isavar{sMem}\ \isavar{sAll}\ \isavar{W}\ \isavar{ent}\ \isavar{n}\ \isavar{Ub}\ \isavar{{\isasymDelta}{\isadigit{0}}{\isachardot}{\kern0pt}{\isadigit{0}}}\ {\isasymequiv}\ {\isacharparenleft}{\kern0pt}\isaconst{wfcW}\ \isavar{W}\ \isavar{{\isasymDelta}{\isadigit{0}}{\isachardot}{\kern0pt}{\isadigit{0}}}\ {\isasymand}\ {\isacharparenleft}{\kern0pt}{\isasymforall}\isabound{i}{\isacharless}{\kern0pt}\isavar{n}{\isachardot}{\kern0pt}\ \isavar{ent}\ \isavar{{\isasymDelta}{\isadigit{0}}{\isachardot}{\kern0pt}{\isadigit{0}}}\ {\isacharparenleft}{\kern0pt}\isavar{sS}\ {\isacharparenleft}{\kern0pt}\isavar{Ub}\ \isabound{i}{\isacharparenright}{\kern0pt}{\isacharparenright}{\kern0pt}{\isacharparenright}{\kern0pt}{\isacharparenright}{\kern0pt}\ {\isasymand}\ {\isacharparenleft}{\kern0pt}{\isasymforall}\isabound{i}{\isacharless}{\kern0pt}\isavar{n}{\isachardot}{\kern0pt}\ \isavar{ent}\ \isavar{{\isasymDelta}{\isadigit{0}}{\isachardot}{\kern0pt}{\isadigit{0}}}\ {\isacharparenleft}{\kern0pt}\isaconst{gset{\isacharunderscore}{\kern0pt}ops{\isachardot}{\kern0pt}gml{\isacharunderscore}{\kern0pt}Univ{\isadigit{0}}}\ \isavar{sEq}\ \isavar{sMem}\ \isavar{sAll}\ {\isacharparenleft}{\kern0pt}\isavar{Ub}\ \isabound{i}{\isacharparenright}{\kern0pt}{\isacharparenright}{\kern0pt}{\isacharparenright}{\kern0pt}\ {\isasymand}\ {\isacharparenleft}{\kern0pt}{\isasymforall}\isabound{i}{\isachardot}{\kern0pt}\ \isaconst{Suc}\ \isabound{i}\ {\isacharless}{\kern0pt}\ \isavar{n}\ {\isasymlongrightarrow}\ \isavar{ent}\ \isavar{{\isasymDelta}{\isadigit{0}}{\isachardot}{\kern0pt}{\isadigit{0}}}\ {\isacharparenleft}{\kern0pt}\isavar{sMem}\ {\isacharparenleft}{\kern0pt}\isavar{Ub}\ \isabound{i}{\isacharparenright}{\kern0pt}\ {\isacharparenleft}{\kern0pt}\isavar{Ub}\ {\isacharparenleft}{\kern0pt}\isaconst{Suc}\ \isabound{i}{\isacharparenright}{\kern0pt}{\isacharparenright}{\kern0pt}{\isacharparenright}{\kern0pt}{\isacharparenright}{\kern0pt}}%
}%
\SNIP{Hybrids-Paper-Statements:thm:gmt-rules-def-0}{%
\isakeywordONE{thm}\isamarkupfalse%
\ gmt{\isacharunderscore}{\kern0pt}rules{\isacharunderscore}{\kern0pt}def%
\isanewline%
}%
\SNIP{Hybrids-Paper-Statements:thm:gmt-rules-def-1}{%
\isa{\isaconst{gmt{\isacharunderscore}{\kern0pt}rules}\ \isavar{nb}\ \isavar{Ty}\ \isavar{TyEq}\ \isavar{El}\ \isavar{ElEq}\ \isavar{Mor}\ {\isasymequiv}\ \isaconst{gmt{\isacharunderscore}{\kern0pt}rules{\isacharunderscore}{\kern0pt}fin}\ \isavar{nb}\ \isavar{Ty}\ \isavar{TyEq}\ \isavar{El}\ \isavar{ElEq}\ \isavar{Mor}\ {\isasymand}\ \isaconst{gmt{\isacharunderscore}{\kern0pt}rules{\isacharunderscore}{\kern0pt}axioms}\ \isavar{nb}\ \isavar{Ty}\ \isavar{TyEq}\ \isavar{El}\ \isavar{ElEq}}%
}%
\SNIP{Hybrids-Paper-Statements:thm:gmt-rules-axioms-def-0}{%
\isakeywordONE{thm}\isamarkupfalse%
\ gmt{\isacharunderscore}{\kern0pt}rules{\isacharunderscore}{\kern0pt}axioms{\isacharunderscore}{\kern0pt}def%
\isanewline%
}%
\SNIP{Hybrids-Paper-Statements:thm:gmt-rules-axioms-def-1}{%
\isa{\isaconst{gmt{\isacharunderscore}{\kern0pt}rules{\isacharunderscore}{\kern0pt}axioms}\ \isavar{nb}\ \isavar{Ty}\ \isavar{TyEq}\ \isavar{El}\ \isavar{ElEq}\ {\isasymequiv}\ {\isacharparenleft}{\kern0pt}{\isacharparenleft}{\kern0pt}{\isacharparenleft}{\kern0pt}{\isasymforall}\isabound{{\isasymGamma}}{\isachardot}{\kern0pt}\ \isavar{Ty}\ \isabound{{\isasymGamma}}\ \isaconst{gmtNat}{\isacharparenright}{\kern0pt}\ {\isasymand}\ {\isacharparenleft}{\kern0pt}{\isasymforall}\isabound{{\isasymGamma}}{\isachardot}{\kern0pt}\ \isavar{El}\ \isabound{{\isasymGamma}}\ \isaconst{gmtZero}\ \isaconst{gmtNat}{\isacharparenright}{\kern0pt}{\isacharparenright}{\kern0pt}\ {\isasymand}\ {\isacharparenleft}{\kern0pt}{\isasymforall}\isabound{{\isasymGamma}}\ \isabound{n}{\isachardot}{\kern0pt}\ \isavar{El}\ \isabound{{\isasymGamma}}\ \isabound{n}\ \isaconst{gmtNat}\ {\isasymlongrightarrow}\ \isavar{El}\ \isabound{{\isasymGamma}}\ {\isacharparenleft}{\kern0pt}\isaconst{gmtSuc}\ \isabound{n}{\isacharparenright}{\kern0pt}\ \isaconst{gmtNat}{\isacharparenright}{\kern0pt}\ {\isasymand}\ {\isacharparenleft}{\kern0pt}{\isasymforall}\isabound{{\isasymGamma}}\ \isabound{n}\ \isabound{n{\isacharprime}{\kern0pt}}{\isachardot}{\kern0pt}\ \isavar{ElEq}\ \isabound{{\isasymGamma}}\ \isabound{n}\ \isabound{n{\isacharprime}{\kern0pt}}\ \isaconst{gmtNat}\ {\isasymlongrightarrow}\ \isavar{ElEq}\ \isabound{{\isasymGamma}}\ {\isacharparenleft}{\kern0pt}\isaconst{gmtSuc}\ \isabound{n}{\isacharparenright}{\kern0pt}\ {\isacharparenleft}{\kern0pt}\isaconst{gmtSuc}\ \isabound{n{\isacharprime}{\kern0pt}}{\isacharparenright}{\kern0pt}\ \isaconst{gmtNat}{\isacharparenright}{\kern0pt}\ {\isasymand}\ {\isacharparenleft}{\kern0pt}{\isasymforall}\isabound{{\isasymGamma}}\ \isabound{C}\ \isabound{z}\ \isabound{s}\ \isabound{n}{\isachardot}{\kern0pt}\ \isavar{Ty}\ {\isacharparenleft}{\kern0pt}\isaconst{gmtNat}\ {\isacharhash}{\kern0pt}\ \isabound{{\isasymGamma}}{\isacharparenright}{\kern0pt}\ \isabound{C}\ {\isasymlongrightarrow}\ \isavar{El}\ \isabound{{\isasymGamma}}\ \isabound{z}\ {\isacharparenleft}{\kern0pt}\isaconst{gmt{\isacharunderscore}{\kern0pt}instT}\ \isaconst{gmtZero}\ \isabound{C}{\isacharparenright}{\kern0pt}\ {\isasymlongrightarrow}\ \isavar{El}\ {\isacharparenleft}{\kern0pt}\isabound{C}\ {\isacharhash}{\kern0pt}\ \isaconst{gmtNat}\ {\isacharhash}{\kern0pt}\ \isabound{{\isasymGamma}}{\isacharparenright}{\kern0pt}\ \isabound{s}\ {\isacharparenleft}{\kern0pt}\isaconst{gmt{\isacharunderscore}{\kern0pt}mSuc}\ \isabound{C}{\isacharparenright}{\kern0pt}\ {\isasymlongrightarrow}\ \isavar{El}\ \isabound{{\isasymGamma}}\ \isabound{n}\ \isaconst{gmtNat}\ {\isasymlongrightarrow}\ \isavar{El}\ \isabound{{\isasymGamma}}\ {\isacharparenleft}{\kern0pt}\isaconst{gmtRec}\ \isabound{C}\ \isabound{z}\ \isabound{s}\ \isabound{n}{\isacharparenright}{\kern0pt}\ {\isacharparenleft}{\kern0pt}\isaconst{gmt{\isacharunderscore}{\kern0pt}instT}\ \isabound{n}\ \isabound{C}{\isacharparenright}{\kern0pt}{\isacharparenright}{\kern0pt}{\isacharparenright}{\kern0pt}\ {\isasymand}\ {\isacharparenleft}{\kern0pt}{\isacharparenleft}{\kern0pt}{\isasymforall}\isabound{{\isasymGamma}}\ \isabound{C}\ \isabound{C{\isacharprime}{\kern0pt}}\ \isabound{z}\ \isabound{z{\isacharprime}{\kern0pt}}\ \isabound{s}\ \isabound{s{\isacharprime}{\kern0pt}}\ \isabound{n}\ \isabound{n{\isacharprime}{\kern0pt}}{\isachardot}{\kern0pt}\ \isavar{Ty}\ {\isacharparenleft}{\kern0pt}\isaconst{gmtNat}\ {\isacharhash}{\kern0pt}\ \isabound{{\isasymGamma}}{\isacharparenright}{\kern0pt}\ \isabound{C}\ {\isasymlongrightarrow}\ \isavar{TyEq}\ {\isacharparenleft}{\kern0pt}\isaconst{gmtNat}\ {\isacharhash}{\kern0pt}\ \isabound{{\isasymGamma}}{\isacharparenright}{\kern0pt}\ \isabound{C}\ \isabound{C{\isacharprime}{\kern0pt}}\ {\isasymlongrightarrow}\ \isavar{ElEq}\ \isabound{{\isasymGamma}}\ \isabound{z}\ \isabound{z{\isacharprime}{\kern0pt}}\ {\isacharparenleft}{\kern0pt}\isaconst{gmt{\isacharunderscore}{\kern0pt}instT}\ \isaconst{gmtZero}\ \isabound{C}{\isacharparenright}{\kern0pt}\ {\isasymlongrightarrow}\ \isavar{ElEq}\ {\isacharparenleft}{\kern0pt}\isabound{C}\ {\isacharhash}{\kern0pt}\ \isaconst{gmtNat}\ {\isacharhash}{\kern0pt}\ \isabound{{\isasymGamma}}{\isacharparenright}{\kern0pt}\ \isabound{s}\ \isabound{s{\isacharprime}{\kern0pt}}\ {\isacharparenleft}{\kern0pt}\isaconst{gmt{\isacharunderscore}{\kern0pt}mSuc}\ \isabound{C}{\isacharparenright}{\kern0pt}\ {\isasymlongrightarrow}\ \isavar{ElEq}\ \isabound{{\isasymGamma}}\ \isabound{n}\ \isabound{n{\isacharprime}{\kern0pt}}\ \isaconst{gmtNat}\ {\isasymlongrightarrow}\ \isavar{ElEq}\ \isabound{{\isasymGamma}}\ {\isacharparenleft}{\kern0pt}\isaconst{gmtRec}\ \isabound{C}\ \isabound{z}\ \isabound{s}\ \isabound{n}{\isacharparenright}{\kern0pt}\ {\isacharparenleft}{\kern0pt}\isaconst{gmtRec}\ \isabound{C{\isacharprime}{\kern0pt}}\ \isabound{z{\isacharprime}{\kern0pt}}\ \isabound{s{\isacharprime}{\kern0pt}}\ \isabound{n{\isacharprime}{\kern0pt}}{\isacharparenright}{\kern0pt}\ {\isacharparenleft}{\kern0pt}\isaconst{gmt{\isacharunderscore}{\kern0pt}instT}\ \isabound{n}\ \isabound{C}{\isacharparenright}{\kern0pt}{\isacharparenright}{\kern0pt}\ {\isasymand}\ {\isacharparenleft}{\kern0pt}{\isasymforall}\isabound{{\isasymGamma}}\ \isabound{C}\ \isabound{z}\ \isabound{s}{\isachardot}{\kern0pt}\ \isavar{Ty}\ {\isacharparenleft}{\kern0pt}\isaconst{gmtNat}\ {\isacharhash}{\kern0pt}\ \isabound{{\isasymGamma}}{\isacharparenright}{\kern0pt}\ \isabound{C}\ {\isasymlongrightarrow}\ \isavar{El}\ \isabound{{\isasymGamma}}\ \isabound{z}\ {\isacharparenleft}{\kern0pt}\isaconst{gmt{\isacharunderscore}{\kern0pt}instT}\ \isaconst{gmtZero}\ \isabound{C}{\isacharparenright}{\kern0pt}\ {\isasymlongrightarrow}\ \isavar{El}\ {\isacharparenleft}{\kern0pt}\isabound{C}\ {\isacharhash}{\kern0pt}\ \isaconst{gmtNat}\ {\isacharhash}{\kern0pt}\ \isabound{{\isasymGamma}}{\isacharparenright}{\kern0pt}\ \isabound{s}\ {\isacharparenleft}{\kern0pt}\isaconst{gmt{\isacharunderscore}{\kern0pt}mSuc}\ \isabound{C}{\isacharparenright}{\kern0pt}\ {\isasymlongrightarrow}\ \isavar{ElEq}\ \isabound{{\isasymGamma}}\ {\isacharparenleft}{\kern0pt}\isaconst{gmtRec}\ \isabound{C}\ \isabound{z}\ \isabound{s}\ \isaconst{gmtZero}{\isacharparenright}{\kern0pt}\ \isabound{z}\ {\isacharparenleft}{\kern0pt}\isaconst{gmt{\isacharunderscore}{\kern0pt}instT}\ \isaconst{gmtZero}\ \isabound{C}{\isacharparenright}{\kern0pt}{\isacharparenright}{\kern0pt}{\isacharparenright}{\kern0pt}\ {\isasymand}\ {\isacharparenleft}{\kern0pt}{\isasymforall}\isabound{{\isasymGamma}}\ \isabound{C}\ \isabound{z}\ \isabound{s}\ \isabound{n}{\isachardot}{\kern0pt}\ \isavar{Ty}\ {\isacharparenleft}{\kern0pt}\isaconst{gmtNat}\ {\isacharhash}{\kern0pt}\ \isabound{{\isasymGamma}}{\isacharparenright}{\kern0pt}\ \isabound{C}\ {\isasymlongrightarrow}\ \isavar{El}\ \isabound{{\isasymGamma}}\ \isabound{z}\ {\isacharparenleft}{\kern0pt}\isaconst{gmt{\isacharunderscore}{\kern0pt}instT}\ \isaconst{gmtZero}\ \isabound{C}{\isacharparenright}{\kern0pt}\ {\isasymlongrightarrow}\ \isavar{El}\ {\isacharparenleft}{\kern0pt}\isabound{C}\ {\isacharhash}{\kern0pt}\ \isaconst{gmtNat}\ {\isacharhash}{\kern0pt}\ \isabound{{\isasymGamma}}{\isacharparenright}{\kern0pt}\ \isabound{s}\ {\isacharparenleft}{\kern0pt}\isaconst{gmt{\isacharunderscore}{\kern0pt}mSuc}\ \isabound{C}{\isacharparenright}{\kern0pt}\ {\isasymlongrightarrow}\ \isavar{El}\ \isabound{{\isasymGamma}}\ \isabound{n}\ \isaconst{gmtNat}\ {\isasymlongrightarrow}\ \isavar{ElEq}\ \isabound{{\isasymGamma}}\ {\isacharparenleft}{\kern0pt}\isaconst{gmtRec}\ \isabound{C}\ \isabound{z}\ \isabound{s}\ {\isacharparenleft}{\kern0pt}\isaconst{gmtSuc}\ \isabound{n}{\isacharparenright}{\kern0pt}{\isacharparenright}{\kern0pt}\ {\isacharparenleft}{\kern0pt}\isaconst{gmt{\isacharunderscore}{\kern0pt}inst{\isadigit{2}}O}\ \isabound{n}\ {\isacharparenleft}{\kern0pt}\isaconst{gmtRec}\ \isabound{C}\ \isabound{z}\ \isabound{s}\ \isabound{n}{\isacharparenright}{\kern0pt}\ \isabound{s}{\isacharparenright}{\kern0pt}\ {\isacharparenleft}{\kern0pt}\isaconst{gmt{\isacharunderscore}{\kern0pt}instT}\ {\isacharparenleft}{\kern0pt}\isaconst{gmtSuc}\ \isabound{n}{\isacharparenright}{\kern0pt}\ \isabound{C}{\isacharparenright}{\kern0pt}{\isacharparenright}{\kern0pt}\ {\isasymand}\ {\isacharparenleft}{\kern0pt}{\isasymforall}\isabound{l}\ \isabound{{\isasymGamma}}{\isachardot}{\kern0pt}\ \isaconst{enat}\ \isabound{l}\ {\isacharless}{\kern0pt}\ \isavar{nb}\ {\isasymlongrightarrow}\ \isavar{El}\ \isabound{{\isasymGamma}}\ \isaconst{gmtCNat}\ {\isacharparenleft}{\kern0pt}\isaconst{gmtU}\ \isabound{l}{\isacharparenright}{\kern0pt}{\isacharparenright}{\kern0pt}\ {\isasymand}\ {\isacharparenleft}{\kern0pt}{\isasymforall}\isabound{l}\ \isabound{{\isasymGamma}}{\isachardot}{\kern0pt}\ \isaconst{enat}\ \isabound{l}\ {\isacharless}{\kern0pt}\ \isavar{nb}\ {\isasymlongrightarrow}\ \isavar{TyEq}\ \isabound{{\isasymGamma}}\ {\isacharparenleft}{\kern0pt}\isaconst{gmtT}\ \isabound{l}\ \isaconst{gmtCNat}{\isacharparenright}{\kern0pt}\ \isaconst{gmtNat}{\isacharparenright}{\kern0pt}}%
}%
\SNIP{Hybrids-Paper-Statements:thm:gpg-rimp-core-def-0}{%
\isakeywordONE{thm}\isamarkupfalse%
\ gpg{\isacharunderscore}{\kern0pt}rimp{\isacharunderscore}{\kern0pt}core{\isacharunderscore}{\kern0pt}def%
\isanewline%
}%
\SNIP{Hybrids-Paper-Statements:thm:gpg-rimp-core-def-1}{%
\isa{\isaconst{gpg{\isacharunderscore}{\kern0pt}rimp{\isacharunderscore}{\kern0pt}core}\ \isavar{ent}\ \isavar{imp{\isadigit{2}}{\isachardot}{\kern0pt}{\isadigit{0}}}\ {\isasymequiv}\ \isaconst{gcalc}\ \isavar{ent}\ {\isasymand}\ \isaconst{gpg{\isacharunderscore}{\kern0pt}rimp{\isacharunderscore}{\kern0pt}core{\isacharunderscore}{\kern0pt}axioms}\ \isavar{ent}\ \isavar{imp{\isadigit{2}}{\isachardot}{\kern0pt}{\isadigit{0}}}}%
}%
\SNIP{Hybrids-Paper-Statements:thm:gpg-rimp-core-axioms-def+1-0}{%
\isakeywordONE{thm}\isamarkupfalse%
\ gpg{\isacharunderscore}{\kern0pt}rimp{\isacharunderscore}{\kern0pt}core{\isacharunderscore}{\kern0pt}axioms{\isacharunderscore}{\kern0pt}def%
\isanewline%
}%
\SNIP{Hybrids-Paper-Statements:thm:gpg-rimp-core-axioms-def+1-1}{%
\isa{\isaconst{gpg{\isacharunderscore}{\kern0pt}rimp{\isacharunderscore}{\kern0pt}core{\isacharunderscore}{\kern0pt}axioms}\ \isavar{ent}\ \isavar{imp{\isadigit{2}}{\isachardot}{\kern0pt}{\isadigit{0}}}\ {\isasymequiv}\ {\isacharparenleft}{\kern0pt}{\isasymforall}\isabound{a}\ \isabound{b}{\isachardot}{\kern0pt}\ \isaconst{rga{\isachardot}{\kern0pt}wft}\ {\isacharparenleft}{\kern0pt}\isavar{imp{\isadigit{2}}{\isachardot}{\kern0pt}{\isadigit{0}}}\ \isabound{a}\ \isabound{b}{\isacharparenright}{\kern0pt}\ {\isacharequal}{\kern0pt}\ {\isacharparenleft}{\kern0pt}\isaconst{rga{\isachardot}{\kern0pt}wft}\ \isabound{a}\ {\isasymand}\ \isaconst{rga{\isachardot}{\kern0pt}wft}\ \isabound{b}{\isacharparenright}{\kern0pt}{\isacharparenright}{\kern0pt}\ {\isasymand}\ {\isacharparenleft}{\kern0pt}{\isasymforall}\isabound{t}\ \isabound{a}\ \isabound{b}{\isachardot}{\kern0pt}\ \isaconst{rga{\isachardot}{\kern0pt}bsub}\ \isabound{t}\ {\isacharparenleft}{\kern0pt}\isavar{imp{\isadigit{2}}{\isachardot}{\kern0pt}{\isadigit{0}}}\ \isabound{a}\ \isabound{b}{\isacharparenright}{\kern0pt}\ {\isacharequal}{\kern0pt}\ \isavar{imp{\isadigit{2}}{\isachardot}{\kern0pt}{\isadigit{0}}}\ {\isacharparenleft}{\kern0pt}\isaconst{rga{\isachardot}{\kern0pt}bsub}\ \isabound{t}\ \isabound{a}{\isacharparenright}{\kern0pt}\ {\isacharparenleft}{\kern0pt}\isaconst{rga{\isachardot}{\kern0pt}bsub}\ \isabound{t}\ \isabound{b}{\isacharparenright}{\kern0pt}{\isacharparenright}{\kern0pt}\ {\isasymand}\ {\isacharparenleft}{\kern0pt}{\isasymforall}\isabound{{\isasymGamma}}\ \isabound{a}\ \isabound{b}{\isachardot}{\kern0pt}\ \isavar{ent}\ \isabound{{\isasymGamma}}\ {\isacharparenleft}{\kern0pt}\isavar{imp{\isadigit{2}}{\isachardot}{\kern0pt}{\isadigit{0}}}\ \isabound{a}\ \isabound{b}{\isacharparenright}{\kern0pt}\ {\isasymlongrightarrow}\ \isavar{ent}\ \isabound{{\isasymGamma}}\ \isabound{a}\ {\isasymlongrightarrow}\ \isavar{ent}\ \isabound{{\isasymGamma}}\ \isabound{b}{\isacharparenright}{\kern0pt}}%
}%
\SNIP{Hybrids-Paper-Statements:thm:gsem-gfix-def-0}{%
\isakeywordONE{thm}\isamarkupfalse%
\ gsem{\isacharunderscore}{\kern0pt}gfix{\isacharunderscore}{\kern0pt}def%
\isanewline%
}%
\SNIP{Hybrids-Paper-Statements:thm:gsem-gfix-def-1}{%
\isa{\isaconst{gsem{\isacharunderscore}{\kern0pt}gfix}\ \isavar{S}\ {\isasymequiv}\ \isaconst{gsem}\ \isavar{S}\ {\isasymand}\ \isaconst{gstep{\isacharunderscore}{\kern0pt}gfix}\ \isavar{S}}%
}%
\SNIP{Hybrids-Paper-Statements:thm:gzw-found-decA-def-0}{%
\isakeywordONE{thm}\isamarkupfalse%
\ gzw{\isacharunderscore}{\kern0pt}found{\isacharunderscore}{\kern0pt}decA{\isacharunderscore}{\kern0pt}def%
\isanewline%
}%
\SNIP{Hybrids-Paper-Statements:thm:gzw-found-decA-def-1}{%
\isa{\isaconst{gzw{\isacharunderscore}{\kern0pt}found{\isacharunderscore}{\kern0pt}decA}\ \isavar{mem}\ \isavar{memp}\ \isavar{mpair}\ \isavar{muni}\ \isavar{mpow}\ \isavar{mrep}\ \isavar{msep}\ \isavar{momg}\ \isavar{mch}\ \isavar{gzh}\ \isavar{gzv}\ {\isasymequiv}\ \isaconst{gzf{\isacharunderscore}{\kern0pt}evalA}\ \isavar{mem}\ \isavar{memp}\ \isavar{mpair}\ \isavar{muni}\ \isavar{mpow}\ \isavar{mrep}\ \isavar{msep}\ \isavar{momg}\ \isavar{mch}\ \isavar{gzh}\ \isavar{gzv}\ {\isasymand}\ \isaconst{gzw{\isacharunderscore}{\kern0pt}found{\isacharunderscore}{\kern0pt}decA{\isacharunderscore}{\kern0pt}axioms}\ \isavar{mem}\ \isavar{gzv}}%
}%
\SNIP{Hybrids-Paper-Statements:thm:gzw-found-decA-axioms-def-0}{%
\isakeywordONE{thm}\isamarkupfalse%
\ gzw{\isacharunderscore}{\kern0pt}found{\isacharunderscore}{\kern0pt}decA{\isacharunderscore}{\kern0pt}axioms{\isacharunderscore}{\kern0pt}def%
\isanewline%
}%
\SNIP{Hybrids-Paper-Statements:thm:gzw-found-decA-axioms-def-1}{%
\isa{\isaconst{gzw{\isacharunderscore}{\kern0pt}found{\isacharunderscore}{\kern0pt}decA{\isacharunderscore}{\kern0pt}axioms}\ \isavar{mem}\ \isavar{gzv}\ {\isasymequiv}\ {\isasymforall}\isabound{{\isasymrho}}\ \isabound{f}\ \isabound{x}{\isachardot}{\kern0pt}\ \isavar{gzv}\ \isabound{{\isasymrho}}\ {\isacharparenleft}{\kern0pt}\isaconst{rga{\isachardot}{\kern0pt}gzAll}\ {\isacharparenleft}{\kern0pt}\isactrlbold {\isasymlambda}\isaconst{rga{\isachardot}{\kern0pt}trmTypeBool}\ {\isacharparenleft}{\kern0pt}\isaconst{rga{\isachardot}{\kern0pt}trmApp}\ {\isacharparenleft}{\kern0pt}{\isasymupharpoonleft}\isabound{f}{\isacharparenright}{\kern0pt}\ \isactrlbold v\isactrlsub {\isadigit{0}}{\isacharparenright}{\kern0pt}{\isacharparenright}{\kern0pt}{\isacharparenright}{\kern0pt}\ {\isacharparenleft}{\kern0pt}\isaconst{VN}\ {\isasymlbrace}\isaconst{True}{\isasymrbrace}{\isacharparenright}{\kern0pt}\ {\isasymlongrightarrow}\ {\isacharparenleft}{\kern0pt}{\isasymforall}\isabound{x}{\isachardot}{\kern0pt}\ {\isacharparenleft}{\kern0pt}{\isasymforall}\isabound{y}{\isachardot}{\kern0pt}\ \isavar{mem}\ \isabound{y}\ \isabound{x}\ {\isasymlongrightarrow}\ \isavar{gzv}\ {\isacharparenleft}{\kern0pt}\isaconst{case{\isacharunderscore}{\kern0pt}nat}\ {\isacharparenleft}{\kern0pt}\isaconst{VS}\ \isabound{y}{\isacharparenright}{\kern0pt}\ \isabound{{\isasymrho}}{\isacharparenright}{\kern0pt}\ {\isacharparenleft}{\kern0pt}\isaconst{rga{\isachardot}{\kern0pt}trmApp}\ {\isacharparenleft}{\kern0pt}{\isasymupharpoonleft}\isabound{f}{\isacharparenright}{\kern0pt}\ \isactrlbold v\isactrlsub {\isadigit{0}}{\isacharparenright}{\kern0pt}\ {\isacharparenleft}{\kern0pt}\isaconst{VN}\ {\isasymlbrace}\isaconst{True}{\isasymrbrace}{\isacharparenright}{\kern0pt}{\isacharparenright}{\kern0pt}\ {\isasymlongrightarrow}\ \isavar{gzv}\ {\isacharparenleft}{\kern0pt}\isaconst{case{\isacharunderscore}{\kern0pt}nat}\ {\isacharparenleft}{\kern0pt}\isaconst{VS}\ \isabound{x}{\isacharparenright}{\kern0pt}\ \isabound{{\isasymrho}}{\isacharparenright}{\kern0pt}\ {\isacharparenleft}{\kern0pt}\isaconst{rga{\isachardot}{\kern0pt}trmApp}\ {\isacharparenleft}{\kern0pt}{\isasymupharpoonleft}\isabound{f}{\isacharparenright}{\kern0pt}\ \isactrlbold v\isactrlsub {\isadigit{0}}{\isacharparenright}{\kern0pt}\ {\isacharparenleft}{\kern0pt}\isaconst{VN}\ {\isasymlbrace}\isaconst{True}{\isasymrbrace}{\isacharparenright}{\kern0pt}{\isacharparenright}{\kern0pt}\ {\isasymlongrightarrow}\ \isavar{gzv}\ {\isacharparenleft}{\kern0pt}\isaconst{case{\isacharunderscore}{\kern0pt}nat}\ {\isacharparenleft}{\kern0pt}\isaconst{VS}\ \isabound{x}{\isacharparenright}{\kern0pt}\ \isabound{{\isasymrho}}{\isacharparenright}{\kern0pt}\ {\isacharparenleft}{\kern0pt}\isaconst{rga{\isachardot}{\kern0pt}trmApp}\ {\isacharparenleft}{\kern0pt}{\isasymupharpoonleft}\isabound{f}{\isacharparenright}{\kern0pt}\ \isactrlbold v\isactrlsub {\isadigit{0}}{\isacharparenright}{\kern0pt}\ {\isacharparenleft}{\kern0pt}\isaconst{VN}\ {\isasymlbrace}\isaconst{True}{\isasymrbrace}{\isacharparenright}{\kern0pt}}%
}%
\SNIP{Hybrids-Paper-Statements:thm:gzw-sepA-def-0}{%
\isakeywordONE{thm}\isamarkupfalse%
\ gzw{\isacharunderscore}{\kern0pt}sepA{\isacharunderscore}{\kern0pt}def%
\isanewline%
}%
\SNIP{Hybrids-Paper-Statements:thm:gzw-sepA-def-1}{%
\isa{\isaconst{gzw{\isacharunderscore}{\kern0pt}sepA}\ \isavar{mem}\ \isavar{memp}\ \isavar{mpair}\ \isavar{muni}\ \isavar{mpow}\ \isavar{mrep}\ \isavar{msep}\ \isavar{momg}\ \isavar{mch}\ \isavar{gzh}\ \isavar{gzv}\ {\isasymequiv}\ \isaconst{gzf{\isacharunderscore}{\kern0pt}evalA}\ \isavar{mem}\ \isavar{memp}\ \isavar{mpair}\ \isavar{muni}\ \isavar{mpow}\ \isavar{mrep}\ \isavar{msep}\ \isavar{momg}\ \isavar{mch}\ \isavar{gzh}\ \isavar{gzv}\ {\isasymand}\ \isaconst{gzw{\isacharunderscore}{\kern0pt}sepA{\isacharunderscore}{\kern0pt}axioms}\ \isavar{mem}\ \isavar{msep}\ \isavar{gzv}}%
}%
\SNIP{Hybrids-Paper-Statements:thm:gzw-sepA-axioms-def-0}{%
\isakeywordONE{thm}\isamarkupfalse%
\ gzw{\isacharunderscore}{\kern0pt}sepA{\isacharunderscore}{\kern0pt}axioms{\isacharunderscore}{\kern0pt}def%
\isanewline%
}%
\SNIP{Hybrids-Paper-Statements:thm:gzw-sepA-axioms-def-1}{%
\isa{\isaconst{gzw{\isacharunderscore}{\kern0pt}sepA{\isacharunderscore}{\kern0pt}axioms}\ \isavar{mem}\ \isavar{msep}\ \isavar{gzv}\ {\isasymequiv}\ {\isasymforall}\isabound{{\isasymrho}}\ \isabound{a}\ \isabound{A}\ \isabound{f}\ \isabound{z}{\isachardot}{\kern0pt}\ \isavar{gzv}\ \isabound{{\isasymrho}}\ \isabound{a}\ {\isacharparenleft}{\kern0pt}\isaconst{VS}\ \isabound{A}{\isacharparenright}{\kern0pt}\ {\isasymlongrightarrow}\ \isavar{gzv}\ \isabound{{\isasymrho}}\ {\isacharparenleft}{\kern0pt}\isaconst{gset{\isacharunderscore}{\kern0pt}ops{\isachardot}{\kern0pt}sBall}\ \isaconst{rga{\isachardot}{\kern0pt}gzMem}\ \isaconst{rga{\isachardot}{\kern0pt}gzAll}\ \isabound{a}\ {\isacharparenleft}{\kern0pt}\isactrlbold {\isasymlambda}\isaconst{rga{\isachardot}{\kern0pt}trmTypeBool}\ {\isacharparenleft}{\kern0pt}\isaconst{rga{\isachardot}{\kern0pt}trmApp}\ {\isacharparenleft}{\kern0pt}{\isasymupharpoonleft}\isabound{f}{\isacharparenright}{\kern0pt}\ \isactrlbold v\isactrlsub {\isadigit{0}}{\isacharparenright}{\kern0pt}{\isacharparenright}{\kern0pt}{\isacharparenright}{\kern0pt}\ {\isacharparenleft}{\kern0pt}\isaconst{VN}\ {\isasymlbrace}\isaconst{True}{\isasymrbrace}{\isacharparenright}{\kern0pt}\ {\isasymlongrightarrow}\ \isavar{mem}\ \isabound{z}\ {\isacharparenleft}{\kern0pt}\isavar{msep}\ \isabound{A}\ {\isacharparenleft}{\kern0pt}\isaconst{gzf{\isacharunderscore}{\kern0pt}evalA{\isachardot}{\kern0pt}gzSepP}\ \isavar{mem}\ \isavar{gzv}\ \isabound{{\isasymrho}}\ \isabound{A}\ \isabound{f}{\isacharparenright}{\kern0pt}{\isacharparenright}{\kern0pt}\ {\isacharequal}{\kern0pt}\ {\isacharparenleft}{\kern0pt}\isavar{mem}\ \isabound{z}\ \isabound{A}\ {\isasymand}\ \isaconst{gzf{\isacharunderscore}{\kern0pt}evalA{\isachardot}{\kern0pt}gzSepP}\ \isavar{mem}\ \isavar{gzv}\ \isabound{{\isasymrho}}\ \isabound{A}\ \isabound{f}\ \isabound{z}{\isacharparenright}{\kern0pt}}%
}%
\SNIP{Hybrids-Paper-Statements:thm:gtg-pibF-def-0}{%
\isakeywordONE{thm}\isamarkupfalse%
\ gtg{\isacharunderscore}{\kern0pt}pibF{\isacharunderscore}{\kern0pt}def%
\isanewline%
}%
\SNIP{Hybrids-Paper-Statements:thm:gtg-pibF-def-1}{%
\isa{\isaconst{gtg{\isacharunderscore}{\kern0pt}pibF}\ \isavar{sS}\ \isavar{sEq}\ \isavar{sMem}\ \isavar{sAll}\ \isavar{W}\ \isavar{HS}\ \isavar{ent}\ \isavar{sEmp}\ \isavar{sPair}\ \isavar{sUni}\ \isavar{sPow}\ \isavar{sSep}\ \isavar{sRep}\ {\isasymequiv}\ \isaconst{gml{\isacharunderscore}{\kern0pt}pib}\ \isavar{sS}\ \isavar{sEq}\ \isavar{sMem}\ \isavar{sAll}\ \isavar{W}\ \isavar{HS}\ \isavar{ent}\ \isavar{sEmp}\ \isavar{sPair}\ \isavar{sUni}\ \isavar{sPow}\ \isavar{sSep}\ \isavar{sRep}\ {\isasymand}\ \isaconst{gsetW{\isacharunderscore}{\kern0pt}found{\isacharunderscore}{\kern0pt}dec}\ \isavar{sS}\ \isavar{sEq}\ \isavar{sMem}\ \isavar{sAll}\ \isavar{W}\ \isavar{HS}\ \isavar{ent}}%
}%
\SNIP{Hybrids-Paper-Statements:thm:gx-empty-def-0}{%
\isakeywordONE{thm}\isamarkupfalse%
\ gx{\isacharunderscore}{\kern0pt}empty{\isacharunderscore}{\kern0pt}def%
\isanewline%
}%
\SNIP{Hybrids-Paper-Statements:thm:gx-empty-def-1}{%
\isa{\isaconst{gx{\isacharunderscore}{\kern0pt}empty}\ \isavar{sS}\ \isavar{sEq}\ \isavar{sMem}\ \isavar{sAll}\ \isavar{W}\ \isavar{HS}\ \isavar{ent}\ \isavar{sEmp}\ \isavar{xops}\ \isavar{xar}\ \isavar{XA}\ {\isasymequiv}\ \isaconst{gsetW{\isacharunderscore}{\kern0pt}empty}\ \isavar{sS}\ \isavar{sEq}\ \isavar{sMem}\ \isavar{sAll}\ \isavar{W}\ \isavar{HS}\ \isavar{ent}\ \isavar{sEmp}\ {\isasymand}\ \isaconst{gx{\isacharunderscore}{\kern0pt}lang}\ \isavar{sS}\ \isavar{sEq}\ \isavar{sMem}\ \isavar{sAll}\ \isavar{W}\ \isavar{HS}\ \isavar{xops}\ \isavar{xar}\ \isavar{XA}}%
}%
\SNIP{Hybrids-Paper-Statements:thm:gx-set-def-0}{%
\isakeywordONE{thm}\isamarkupfalse%
\ gx{\isacharunderscore}{\kern0pt}set{\isacharunderscore}{\kern0pt}def%
\isanewline%
}%
\SNIP{Hybrids-Paper-Statements:thm:gx-set-def-1}{%
\isa{\isaconst{gx{\isacharunderscore}{\kern0pt}set}\ \isavar{sS}\ \isavar{sEq}\ \isavar{sMem}\ \isavar{sAll}\ \isavar{W}\ \isavar{HS}\ \isavar{ent}\ \isavar{xops}\ \isavar{xar}\ \isavar{XA}\ {\isasymequiv}\ \isaconst{gsetW}\ \isavar{sS}\ \isavar{sEq}\ \isavar{sMem}\ \isavar{sAll}\ \isavar{W}\ \isavar{HS}\ \isavar{ent}\ {\isasymand}\ \isaconst{gx{\isacharunderscore}{\kern0pt}lang}\ \isavar{sS}\ \isavar{sEq}\ \isavar{sMem}\ \isavar{sAll}\ \isavar{W}\ \isavar{HS}\ \isavar{xops}\ \isavar{xar}\ \isavar{XA}}%
}%
\SNIP{Hybrids-Paper-Statements:thm:gx-core-def-0}{%
\isakeywordONE{thm}\isamarkupfalse%
\ gx{\isacharunderscore}{\kern0pt}core{\isacharunderscore}{\kern0pt}def%
\isanewline%
}%
\SNIP{Hybrids-Paper-Statements:thm:gx-core-def-1}{%
\isa{\isaconst{gx{\isacharunderscore}{\kern0pt}core}\ \isavar{sS}\ \isavar{sEq}\ \isavar{sMem}\ \isavar{sAll}\ \isavar{W}\ \isavar{HS}\ \isavar{ent}\ \isavar{sEmp}\ \isavar{sPair}\ \isavar{sUni}\ \isavar{sPow}\ \isavar{sSep}\ \isavar{sRep}\ \isavar{sCh}\ \isavar{xops}\ \isavar{xar}\ \isavar{XA}\ {\isasymequiv}\ \isaconst{gzfW{\isacharunderscore}{\kern0pt}core}\ \isavar{sS}\ \isavar{sEq}\ \isavar{sMem}\ \isavar{sAll}\ \isavar{W}\ \isavar{HS}\ \isavar{ent}\ \isavar{sEmp}\ \isavar{sPair}\ \isavar{sUni}\ \isavar{sPow}\ \isavar{sSep}\ \isavar{sRep}\ \isavar{sCh}\ {\isasymand}\ \isaconst{gx{\isacharunderscore}{\kern0pt}lang}\ \isavar{sS}\ \isavar{sEq}\ \isavar{sMem}\ \isavar{sAll}\ \isavar{W}\ \isavar{HS}\ \isavar{xops}\ \isavar{xar}\ \isavar{XA}}%
}%
\SNIP{Hybrids-Paper-Statements:thm:gx-dec-def-0}{%
\isakeywordONE{thm}\isamarkupfalse%
\ gx{\isacharunderscore}{\kern0pt}dec{\isacharunderscore}{\kern0pt}def%
\isanewline%
}%
\SNIP{Hybrids-Paper-Statements:thm:gx-dec-def-1}{%
\isa{\isaconst{gx{\isacharunderscore}{\kern0pt}dec}\ \isavar{sS}\ \isavar{sEq}\ \isavar{sMem}\ \isavar{sAll}\ \isavar{W}\ \isavar{HS}\ \isavar{ent}\ \isavar{sEmp}\ \isavar{xops}\ \isavar{xar}\ \isavar{XA}\ {\isasymequiv}\ \isaconst{gsetW{\isacharunderscore}{\kern0pt}empty}\ \isavar{sS}\ \isavar{sEq}\ \isavar{sMem}\ \isavar{sAll}\ \isavar{W}\ \isavar{HS}\ \isavar{ent}\ \isavar{sEmp}\ {\isasymand}\ \isaconst{gsetW{\isacharunderscore}{\kern0pt}sati}\ \isavar{sS}\ \isavar{sEq}\ \isavar{sMem}\ \isavar{sAll}\ \isavar{W}\ \isavar{HS}\ \isavar{ent}\ {\isasymand}\ \isaconst{gx{\isacharunderscore}{\kern0pt}lang}\ \isavar{sS}\ \isavar{sEq}\ \isavar{sMem}\ \isavar{sAll}\ \isavar{W}\ \isavar{HS}\ \isavar{xops}\ \isavar{xar}\ \isavar{XA}}%
}%
\SNIP{Hybrids-Paper-Statements:thm:gx-lang-def-0}{%
\isakeywordONE{thm}\isamarkupfalse%
\ gx{\isacharunderscore}{\kern0pt}lang{\isacharunderscore}{\kern0pt}def%
\isanewline%
}%
\SNIP{Hybrids-Paper-Statements:thm:gx-lang-def-1}{%
\isa{\isaconst{gx{\isacharunderscore}{\kern0pt}lang}\ \isavar{sS}\ \isavar{sEq}\ \isavar{sMem}\ \isavar{sAll}\ \isavar{W}\ \isavar{HS}\ \isavar{xops}\ \isavar{xar}\ \isavar{XA}\ {\isasymequiv}\ \isaconst{gset{\isacharunderscore}{\kern0pt}sigW}\ \isavar{sS}\ \isavar{sEq}\ \isavar{sMem}\ \isavar{sAll}\ \isavar{W}\ \isavar{HS}\ {\isasymand}\ \isaconst{gx{\isacharunderscore}{\kern0pt}lang{\isacharunderscore}{\kern0pt}axioms}\ \isavar{W}\ \isavar{xops}\ \isavar{xar}\ \isavar{XA}}%
}%
\SNIP{Hybrids-Paper-Statements:thm:gx-lang-axioms-def-0}{%
\isakeywordONE{thm}\isamarkupfalse%
\ gx{\isacharunderscore}{\kern0pt}lang{\isacharunderscore}{\kern0pt}axioms{\isacharunderscore}{\kern0pt}def%
\isanewline%
}%
\SNIP{Hybrids-Paper-Statements:thm:gx-lang-axioms-def-1}{%
\isa{\isaconst{gx{\isacharunderscore}{\kern0pt}lang{\isacharunderscore}{\kern0pt}axioms}\ \isavar{W}\ \isavar{xops}\ \isavar{xar}\ \isavar{XA}\ {\isasymequiv}\ {\isacharparenleft}{\kern0pt}{\isasymforall}\isabound{op}\ \isabound{ts}\ \isabound{g}{\isachardot}{\kern0pt}\ \isabound{op}\ {\isasymin}\ \isavar{xops}\ {\isasymlongrightarrow}\ \isaconst{length}\ \isabound{ts}\ {\isacharequal}{\kern0pt}\ \isavar{xar}\ \isabound{op}\ {\isasymlongrightarrow}\ \isabound{g}\ {\isasymdownharpoonleft}\ \isavar{XA}\ \isabound{op}\ \isabound{ts}\ {\isacharequal}{\kern0pt}\ \isavar{XA}\ \isabound{op}\ {\isacharparenleft}{\kern0pt}\isaconst{map}\ {\isacharparenleft}{\kern0pt}\isaconst{trm{\isacharunderscore}{\kern0pt}subf}\ \isabound{g}{\isacharparenright}{\kern0pt}\ \isabound{ts}{\isacharparenright}{\kern0pt}{\isacharparenright}{\kern0pt}\ {\isasymand}\ {\isacharparenleft}{\kern0pt}{\isasymforall}\isabound{op}\ \isabound{ts}{\isachardot}{\kern0pt}\ \isabound{op}\ {\isasymin}\ \isavar{xops}\ {\isasymlongrightarrow}\ \isaconst{length}\ \isabound{ts}\ {\isacharequal}{\kern0pt}\ \isavar{xar}\ \isabound{op}\ {\isasymlongrightarrow}\ {\isacharparenleft}{\kern0pt}{\isasymforall}\isabound{t}{\isachardot}{\kern0pt}\ \isabound{t}\ {\isasymin}\ \isaconst{set}\ \isabound{ts}\ {\isasymlongrightarrow}\ \isavar{W}\ \isabound{t}{\isacharparenright}{\kern0pt}\ {\isasymlongrightarrow}\ \isavar{W}\ {\isacharparenleft}{\kern0pt}\isavar{XA}\ \isabound{op}\ \isabound{ts}{\isacharparenright}{\kern0pt}{\isacharparenright}{\kern0pt}\ {\isasymand}\ {\isacharparenleft}{\kern0pt}{\isasymforall}\isabound{op}\ \isabound{ts}\ \isabound{i}{\isachardot}{\kern0pt}\ \isabound{op}\ {\isasymin}\ \isavar{xops}\ {\isasymlongrightarrow}\ \isaconst{length}\ \isabound{ts}\ {\isacharequal}{\kern0pt}\ \isavar{xar}\ \isabound{op}\ {\isasymlongrightarrow}\ \isaconst{free}\ \isabound{i}\ {\isacharparenleft}{\kern0pt}\isavar{XA}\ \isabound{op}\ \isabound{ts}{\isacharparenright}{\kern0pt}\ {\isasymlongrightarrow}\ {\isacharparenleft}{\kern0pt}{\isasymexists}\isabound{t}{\isasymin}\isaconst{set}\ \isabound{ts}{\isachardot}{\kern0pt}\ \isaconst{free}\ \isabound{i}\ \isabound{t}{\isacharparenright}{\kern0pt}{\isacharparenright}{\kern0pt}}%
}%
\SNIP{Hybrids-Paper-Statements:thm:gsetW-empty-def-0}{%
\isakeywordONE{thm}\isamarkupfalse%
\ gsetW{\isacharunderscore}{\kern0pt}empty{\isacharunderscore}{\kern0pt}def%
\isanewline%
}%
\SNIP{Hybrids-Paper-Statements:thm:gsetW-empty-def-1}{%
\isa{\isaconst{gsetW{\isacharunderscore}{\kern0pt}empty}\ \isavar{sS}\ \isavar{sEq}\ \isavar{sMem}\ \isavar{sAll}\ \isavar{W}\ \isavar{HS}\ \isavar{ent}\ \isavar{sEmp}\ {\isasymequiv}\ \isaconst{gsetW}\ \isavar{sS}\ \isavar{sEq}\ \isavar{sMem}\ \isavar{sAll}\ \isavar{W}\ \isavar{HS}\ \isavar{ent}\ {\isasymand}\ \isaconst{gsetW{\isacharunderscore}{\kern0pt}empty{\isacharunderscore}{\kern0pt}axioms}\ \isavar{sS}\ \isavar{sMem}\ \isavar{W}\ \isavar{ent}\ \isavar{sEmp}}%
}%
\SNIP{Hybrids-Paper-Statements:thm:gsetW-empty-axioms-def-0}{%
\isakeywordONE{thm}\isamarkupfalse%
\ gsetW{\isacharunderscore}{\kern0pt}empty{\isacharunderscore}{\kern0pt}axioms{\isacharunderscore}{\kern0pt}def%
\isanewline%
}%
\SNIP{Hybrids-Paper-Statements:thm:gsetW-empty-axioms-def-1}{%
\isa{\isaconst{gsetW{\isacharunderscore}{\kern0pt}empty{\isacharunderscore}{\kern0pt}axioms}\ \isavar{sS}\ \isavar{sMem}\ \isavar{W}\ \isavar{ent}\ \isavar{sEmp}\ {\isasymequiv}\ {\isacharparenleft}{\kern0pt}{\isacharparenleft}{\kern0pt}{\isasymforall}\isabound{g}{\isachardot}{\kern0pt}\ \isabound{g}\ {\isasymdownharpoonleft}\ \isavar{sEmp}\ {\isacharequal}{\kern0pt}\ \isavar{sEmp}{\isacharparenright}{\kern0pt}\ {\isasymand}\ \isavar{W}\ \isavar{sEmp}{\isacharparenright}{\kern0pt}\ {\isasymand}\ {\isacharparenleft}{\kern0pt}{\isasymforall}\isabound{{\isasymGamma}}{\isachardot}{\kern0pt}\ \isavar{ent}\ \isabound{{\isasymGamma}}\ {\isacharparenleft}{\kern0pt}\isavar{sS}\ \isavar{sEmp}{\isacharparenright}{\kern0pt}{\isacharparenright}{\kern0pt}\ {\isasymand}\ {\isacharparenleft}{\kern0pt}{\isasymforall}\isabound{{\isasymGamma}}\ \isabound{x}{\isachardot}{\kern0pt}\ \isavar{ent}\ \isabound{{\isasymGamma}}\ {\isacharparenleft}{\kern0pt}\isavar{sS}\ \isabound{x}{\isacharparenright}{\kern0pt}\ {\isasymlongrightarrow}\ \isavar{ent}\ \isabound{{\isasymGamma}}\ {\isacharparenleft}{\kern0pt}\isaconst{rga{\isachardot}{\kern0pt}trmNeg}\ {\isacharparenleft}{\kern0pt}\isavar{sMem}\ \isabound{x}\ \isavar{sEmp}{\isacharparenright}{\kern0pt}{\isacharparenright}{\kern0pt}{\isacharparenright}{\kern0pt}}%
}%
\SNIP{Hybrids-Paper-Statements:thm:gzaW-acS-def-0}{%
\isakeywordONE{thm}\isamarkupfalse%
\ gzaW{\isacharunderscore}{\kern0pt}acS{\isacharunderscore}{\kern0pt}def%
\isanewline%
}%
\SNIP{Hybrids-Paper-Statements:thm:gzaW-acS-def-1}{%
\isa{\isaconst{gzaW{\isacharunderscore}{\kern0pt}acS}\ \isavar{sS}\ \isavar{sEq}\ \isavar{sMem}\ \isavar{sAll}\ \isavar{W}\ \isavar{HS}\ \isavar{ent}\ \isavar{sEmp}\ \isavar{sRep}\ \isavar{sCh}\ {\isasymequiv}\ \isaconst{gzaW{\isacharunderscore}{\kern0pt}ac}\ \isavar{sS}\ \isavar{sEq}\ \isavar{sMem}\ \isavar{sAll}\ \isavar{W}\ \isavar{HS}\ \isavar{ent}\ \isavar{sEmp}\ \isavar{sRep}\ \isavar{sCh}\ {\isasymand}\ \isaconst{gsetW{\isacharunderscore}{\kern0pt}sati}\ \isavar{sS}\ \isavar{sEq}\ \isavar{sMem}\ \isavar{sAll}\ \isavar{W}\ \isavar{HS}\ \isavar{ent}}%
}%
\SNIP{Hybrids-Paper-Statements:thm:gzaW-ext-def-0}{%
\isakeywordONE{thm}\isamarkupfalse%
\ gzaW{\isacharunderscore}{\kern0pt}ext{\isacharunderscore}{\kern0pt}def%
\isanewline%
}%
\SNIP{Hybrids-Paper-Statements:thm:gzaW-ext-def-1}{%
\isa{\isaconst{gzaW{\isacharunderscore}{\kern0pt}ext}\ \isavar{sS}\ \isavar{sEq}\ \isavar{sMem}\ \isavar{sAll}\ \isavar{W}\ \isavar{HS}\ \isavar{ent}\ \isavar{sEmp}\ {\isasymequiv}\ \isaconst{gsetW{\isacharunderscore}{\kern0pt}empty}\ \isavar{sS}\ \isavar{sEq}\ \isavar{sMem}\ \isavar{sAll}\ \isavar{W}\ \isavar{HS}\ \isavar{ent}\ \isavar{sEmp}\ {\isasymand}\ \isaconst{gsetW{\isacharunderscore}{\kern0pt}ext{\isacharunderscore}{\kern0pt}bati}\ \isavar{sS}\ \isavar{sEq}\ \isavar{sMem}\ \isavar{sAll}\ \isavar{W}\ \isavar{HS}\ \isavar{ent}}%
}%
\SNIP{Hybrids-Paper-Statements:thm:gzaW-foundS-def-0}{%
\isakeywordONE{thm}\isamarkupfalse%
\ gzaW{\isacharunderscore}{\kern0pt}foundS{\isacharunderscore}{\kern0pt}def%
\isanewline%
}%
\SNIP{Hybrids-Paper-Statements:thm:gzaW-foundS-def-1}{%
\isa{\isaconst{gzaW{\isacharunderscore}{\kern0pt}foundS}\ \isavar{sS}\ \isavar{sEq}\ \isavar{sMem}\ \isavar{sAll}\ \isavar{W}\ \isavar{HS}\ \isavar{ent}\ \isavar{sEmp}\ {\isasymequiv}\ \isaconst{gzaW{\isacharunderscore}{\kern0pt}found}\ \isavar{sS}\ \isavar{sEq}\ \isavar{sMem}\ \isavar{sAll}\ \isavar{W}\ \isavar{HS}\ \isavar{ent}\ \isavar{sEmp}\ {\isasymand}\ \isaconst{gsetW{\isacharunderscore}{\kern0pt}sati}\ \isavar{sS}\ \isavar{sEq}\ \isavar{sMem}\ \isavar{sAll}\ \isavar{W}\ \isavar{HS}\ \isavar{ent}}%
}%
\SNIP{Hybrids-Paper-Statements:thm:gzaW-inf-def-0}{%
\isakeywordONE{thm}\isamarkupfalse%
\ gzaW{\isacharunderscore}{\kern0pt}inf{\isacharunderscore}{\kern0pt}def%
\isanewline%
}%
\SNIP{Hybrids-Paper-Statements:thm:gzaW-inf-def-1}{%
\isa{\isaconst{gzaW{\isacharunderscore}{\kern0pt}inf}\ \isavar{sS}\ \isavar{sEq}\ \isavar{sMem}\ \isavar{sAll}\ \isavar{W}\ \isavar{HS}\ \isavar{ent}\ \isavar{sEmp}\ \isavar{sPair}\ \isavar{sUni}\ \isavar{sOmg}\ {\isasymequiv}\ \isaconst{gsetW{\isacharunderscore}{\kern0pt}inf}\ \isavar{sS}\ \isavar{sEq}\ \isavar{sMem}\ \isavar{sAll}\ \isavar{W}\ \isavar{HS}\ \isavar{ent}\ \isavar{sEmp}\ \isavar{sPair}\ \isavar{sUni}\ \isavar{sOmg}}%
}%
\SNIP{Hybrids-Paper-Statements:thm:gzaW-pair-def-0}{%
\isakeywordONE{thm}\isamarkupfalse%
\ gzaW{\isacharunderscore}{\kern0pt}pair{\isacharunderscore}{\kern0pt}def%
\isanewline%
}%
\SNIP{Hybrids-Paper-Statements:thm:gzaW-pair-def-1}{%
\isa{\isaconst{gzaW{\isacharunderscore}{\kern0pt}pair}\ \isavar{sS}\ \isavar{sEq}\ \isavar{sMem}\ \isavar{sAll}\ \isavar{W}\ \isavar{HS}\ \isavar{ent}\ \isavar{sEmp}\ \isavar{sPair}\ {\isasymequiv}\ \isaconst{gsetW{\isacharunderscore}{\kern0pt}empty}\ \isavar{sS}\ \isavar{sEq}\ \isavar{sMem}\ \isavar{sAll}\ \isavar{W}\ \isavar{HS}\ \isavar{ent}\ \isavar{sEmp}\ {\isasymand}\ \isaconst{gsetW{\isacharunderscore}{\kern0pt}pair}\ \isavar{sS}\ \isavar{sEq}\ \isavar{sMem}\ \isavar{sAll}\ \isavar{W}\ \isavar{HS}\ \isavar{ent}\ \isavar{sPair}}%
}%
\SNIP{Hybrids-Paper-Statements:thm:gzaW-pow-def-0}{%
\isakeywordONE{thm}\isamarkupfalse%
\ gzaW{\isacharunderscore}{\kern0pt}pow{\isacharunderscore}{\kern0pt}def%
\isanewline%
}%
\SNIP{Hybrids-Paper-Statements:thm:gzaW-pow-def-1}{%
\isa{\isaconst{gzaW{\isacharunderscore}{\kern0pt}pow}\ \isavar{sS}\ \isavar{sEq}\ \isavar{sMem}\ \isavar{sAll}\ \isavar{W}\ \isavar{HS}\ \isavar{ent}\ \isavar{sEmp}\ \isavar{sPow}\ {\isasymequiv}\ \isaconst{gsetW{\isacharunderscore}{\kern0pt}empty}\ \isavar{sS}\ \isavar{sEq}\ \isavar{sMem}\ \isavar{sAll}\ \isavar{W}\ \isavar{HS}\ \isavar{ent}\ \isavar{sEmp}\ {\isasymand}\ \isaconst{gsetW{\isacharunderscore}{\kern0pt}pow}\ \isavar{sS}\ \isavar{sEq}\ \isavar{sMem}\ \isavar{sAll}\ \isavar{W}\ \isavar{HS}\ \isavar{ent}\ \isavar{sPow}\ {\isasymand}\ \isaconst{gsetW{\isacharunderscore}{\kern0pt}bati}\ \isavar{sS}\ \isavar{sEq}\ \isavar{sMem}\ \isavar{sAll}\ \isavar{W}\ \isavar{HS}\ \isavar{ent}}%
}%
\SNIP{Hybrids-Paper-Statements:thm:gzfW-core-def-0}{%
\isakeywordONE{thm}\isamarkupfalse%
\ gzfW{\isacharunderscore}{\kern0pt}core{\isacharunderscore}{\kern0pt}def%
\isanewline%
}%
\SNIP{Hybrids-Paper-Statements:thm:gzfW-core-def-1}{%
\isa{\isaconst{gzfW{\isacharunderscore}{\kern0pt}core}\ \isavar{sS}\ \isavar{sEq}\ \isavar{sMem}\ \isavar{sAll}\ \isavar{W}\ \isavar{HS}\ \isavar{ent}\ \isavar{sEmp}\ \isavar{sPair}\ \isavar{sUni}\ \isavar{sPow}\ \isavar{sSep}\ \isavar{sRep}\ \isavar{sCh}\ {\isasymequiv}\ {\isacharparenleft}{\kern0pt}{\isacharparenleft}{\kern0pt}\isaconst{gsetW{\isacharunderscore}{\kern0pt}ext}\ \isavar{sS}\ \isavar{sEq}\ \isavar{sMem}\ \isavar{sAll}\ \isavar{W}\ \isavar{HS}\ \isavar{ent}\ {\isasymand}\ \isaconst{gsetW{\isacharunderscore}{\kern0pt}empty}\ \isavar{sS}\ \isavar{sEq}\ \isavar{sMem}\ \isavar{sAll}\ \isavar{W}\ \isavar{HS}\ \isavar{ent}\ \isavar{sEmp}{\isacharparenright}{\kern0pt}\ {\isasymand}\ \isaconst{gsetW{\isacharunderscore}{\kern0pt}pair}\ \isavar{sS}\ \isavar{sEq}\ \isavar{sMem}\ \isavar{sAll}\ \isavar{W}\ \isavar{HS}\ \isavar{ent}\ \isavar{sPair}\ {\isasymand}\ \isaconst{gsetW{\isacharunderscore}{\kern0pt}union}\ \isavar{sS}\ \isavar{sEq}\ \isavar{sMem}\ \isavar{sAll}\ \isavar{W}\ \isavar{HS}\ \isavar{ent}\ \isavar{sUni}\ {\isasymand}\ \isaconst{gsetW{\isacharunderscore}{\kern0pt}pow}\ \isavar{sS}\ \isavar{sEq}\ \isavar{sMem}\ \isavar{sAll}\ \isavar{W}\ \isavar{HS}\ \isavar{ent}\ \isavar{sPow}{\isacharparenright}{\kern0pt}\ {\isasymand}\ {\isacharparenleft}{\kern0pt}\isaconst{gsetW{\isacharunderscore}{\kern0pt}sep}\ \isavar{sS}\ \isavar{sEq}\ \isavar{sMem}\ \isavar{sAll}\ \isavar{W}\ \isavar{HS}\ \isavar{ent}\ \isavar{sSep}\ {\isasymand}\ \isaconst{gsetW{\isacharunderscore}{\kern0pt}rep}\ \isavar{sS}\ \isavar{sEq}\ \isavar{sMem}\ \isavar{sAll}\ \isavar{W}\ \isavar{HS}\ \isavar{ent}\ \isavar{sRep}\ {\isasymand}\ \isaconst{gsetW{\isacharunderscore}{\kern0pt}bati}\ \isavar{sS}\ \isavar{sEq}\ \isavar{sMem}\ \isavar{sAll}\ \isavar{W}\ \isavar{HS}\ \isavar{ent}{\isacharparenright}{\kern0pt}\ {\isasymand}\ \isaconst{gsetW{\isacharunderscore}{\kern0pt}choice}\ \isavar{sS}\ \isavar{sEq}\ \isavar{sMem}\ \isavar{sAll}\ \isavar{W}\ \isavar{HS}\ \isavar{ent}\ \isavar{sCh}\ {\isasymand}\ \isaconst{gsetW{\isacharunderscore}{\kern0pt}conv}\ \isavar{sS}\ \isavar{sEq}\ \isavar{sMem}\ \isavar{sAll}\ \isavar{W}\ \isavar{HS}\ \isavar{ent}\ {\isasymand}\ \isaconst{gsetW{\isacharunderscore}{\kern0pt}sati}\ \isavar{sS}\ \isavar{sEq}\ \isavar{sMem}\ \isavar{sAll}\ \isavar{W}\ \isavar{HS}\ \isavar{ent}}%
}%
\SNIP{Hybrids-Paper-Statements:thm:gzaW-sep-def-0}{%
\isakeywordONE{thm}\isamarkupfalse%
\ gzaW{\isacharunderscore}{\kern0pt}sep{\isacharunderscore}{\kern0pt}def%
\isanewline%
}%
\SNIP{Hybrids-Paper-Statements:thm:gzaW-sep-def-1}{%
\isa{\isaconst{gzaW{\isacharunderscore}{\kern0pt}sep}\ \isavar{sS}\ \isavar{sEq}\ \isavar{sMem}\ \isavar{sAll}\ \isavar{W}\ \isavar{HS}\ \isavar{ent}\ \isavar{sEmp}\ \isavar{sSep}\ {\isasymequiv}\ \isaconst{gsetW{\isacharunderscore}{\kern0pt}empty}\ \isavar{sS}\ \isavar{sEq}\ \isavar{sMem}\ \isavar{sAll}\ \isavar{W}\ \isavar{HS}\ \isavar{ent}\ \isavar{sEmp}\ {\isasymand}\ \isaconst{gsetW{\isacharunderscore}{\kern0pt}sep}\ \isavar{sS}\ \isavar{sEq}\ \isavar{sMem}\ \isavar{sAll}\ \isavar{W}\ \isavar{HS}\ \isavar{ent}\ \isavar{sSep}\ {\isasymand}\ \isaconst{gsetW{\isacharunderscore}{\kern0pt}sati}\ \isavar{sS}\ \isavar{sEq}\ \isavar{sMem}\ \isavar{sAll}\ \isavar{W}\ \isavar{HS}\ \isavar{ent}}%
}%
\SNIP{Hybrids-Paper-Statements:thm:gzaW-union-def-0}{%
\isakeywordONE{thm}\isamarkupfalse%
\ gzaW{\isacharunderscore}{\kern0pt}union{\isacharunderscore}{\kern0pt}def%
\isanewline%
}%
\SNIP{Hybrids-Paper-Statements:thm:gzaW-union-def-1}{%
\isa{\isaconst{gzaW{\isacharunderscore}{\kern0pt}union}\ \isavar{sS}\ \isavar{sEq}\ \isavar{sMem}\ \isavar{sAll}\ \isavar{W}\ \isavar{HS}\ \isavar{ent}\ \isavar{sEmp}\ \isavar{sUni}\ {\isasymequiv}\ \isaconst{gsetW{\isacharunderscore}{\kern0pt}empty}\ \isavar{sS}\ \isavar{sEq}\ \isavar{sMem}\ \isavar{sAll}\ \isavar{W}\ \isavar{HS}\ \isavar{ent}\ \isavar{sEmp}\ {\isasymand}\ \isaconst{gsetW{\isacharunderscore}{\kern0pt}union}\ \isavar{sS}\ \isavar{sEq}\ \isavar{sMem}\ \isavar{sAll}\ \isavar{W}\ \isavar{HS}\ \isavar{ent}\ \isavar{sUni}}%
}%
\SNIP{Hybrids-Paper-Statements:thm:gzfW-def-0}{%
\isakeywordONE{thm}\isamarkupfalse%
\ gzfW{\isacharunderscore}{\kern0pt}def%
\isanewline%
}%
\SNIP{Hybrids-Paper-Statements:thm:gzfW-def-1}{%
\isa{\isaconst{gzfW}\ \isavar{sS}\ \isavar{sEq}\ \isavar{sMem}\ \isavar{sAll}\ \isavar{W}\ \isavar{HS}\ \isavar{ent}\ \isavar{sEmp}\ \isavar{sPair}\ \isavar{sUni}\ \isavar{sPow}\ \isavar{sSep}\ \isavar{sRep}\ \isavar{sCh}\ \isavar{sOmg}\ {\isasymequiv}\ {\isacharparenleft}{\kern0pt}{\isacharparenleft}{\kern0pt}\isaconst{gsetW{\isacharunderscore}{\kern0pt}ext}\ \isavar{sS}\ \isavar{sEq}\ \isavar{sMem}\ \isavar{sAll}\ \isavar{W}\ \isavar{HS}\ \isavar{ent}\ {\isasymand}\ \isaconst{gsetW{\isacharunderscore}{\kern0pt}empty}\ \isavar{sS}\ \isavar{sEq}\ \isavar{sMem}\ \isavar{sAll}\ \isavar{W}\ \isavar{HS}\ \isavar{ent}\ \isavar{sEmp}\ {\isasymand}\ \isaconst{gsetW{\isacharunderscore}{\kern0pt}pair}\ \isavar{sS}\ \isavar{sEq}\ \isavar{sMem}\ \isavar{sAll}\ \isavar{W}\ \isavar{HS}\ \isavar{ent}\ \isavar{sPair}{\isacharparenright}{\kern0pt}\ {\isasymand}\ \isaconst{gsetW{\isacharunderscore}{\kern0pt}union}\ \isavar{sS}\ \isavar{sEq}\ \isavar{sMem}\ \isavar{sAll}\ \isavar{W}\ \isavar{HS}\ \isavar{ent}\ \isavar{sUni}\ {\isasymand}\ \isaconst{gsetW{\isacharunderscore}{\kern0pt}pow}\ \isavar{sS}\ \isavar{sEq}\ \isavar{sMem}\ \isavar{sAll}\ \isavar{W}\ \isavar{HS}\ \isavar{ent}\ \isavar{sPow}\ {\isasymand}\ \isaconst{gsetW{\isacharunderscore}{\kern0pt}sep}\ \isavar{sS}\ \isavar{sEq}\ \isavar{sMem}\ \isavar{sAll}\ \isavar{W}\ \isavar{HS}\ \isavar{ent}\ \isavar{sSep}{\isacharparenright}{\kern0pt}\ {\isasymand}\ {\isacharparenleft}{\kern0pt}\isaconst{gsetW{\isacharunderscore}{\kern0pt}rep}\ \isavar{sS}\ \isavar{sEq}\ \isavar{sMem}\ \isavar{sAll}\ \isavar{W}\ \isavar{HS}\ \isavar{ent}\ \isavar{sRep}\ {\isasymand}\ \isaconst{gsetW{\isacharunderscore}{\kern0pt}bati}\ \isavar{sS}\ \isavar{sEq}\ \isavar{sMem}\ \isavar{sAll}\ \isavar{W}\ \isavar{HS}\ \isavar{ent}\ {\isasymand}\ \isaconst{gsetW{\isacharunderscore}{\kern0pt}found{\isacharunderscore}{\kern0pt}dec}\ \isavar{sS}\ \isavar{sEq}\ \isavar{sMem}\ \isavar{sAll}\ \isavar{W}\ \isavar{HS}\ \isavar{ent}{\isacharparenright}{\kern0pt}\ {\isasymand}\ {\isacharparenleft}{\kern0pt}\isaconst{gsetW{\isacharunderscore}{\kern0pt}choice}\ \isavar{sS}\ \isavar{sEq}\ \isavar{sMem}\ \isavar{sAll}\ \isavar{W}\ \isavar{HS}\ \isavar{ent}\ \isavar{sCh}\ {\isasymand}\ \isaconst{gsetW{\isacharunderscore}{\kern0pt}sati}\ \isavar{sS}\ \isavar{sEq}\ \isavar{sMem}\ \isavar{sAll}\ \isavar{W}\ \isavar{HS}\ \isavar{ent}{\isacharparenright}{\kern0pt}\ {\isasymand}\ \isaconst{gsetW{\isacharunderscore}{\kern0pt}inf}\ \isavar{sS}\ \isavar{sEq}\ \isavar{sMem}\ \isavar{sAll}\ \isavar{W}\ \isavar{HS}\ \isavar{ent}\ \isavar{sEmp}\ \isavar{sPair}\ \isavar{sUni}\ \isavar{sOmg}\ {\isasymand}\ \isaconst{gsetW{\isacharunderscore}{\kern0pt}conv}\ \isavar{sS}\ \isavar{sEq}\ \isavar{sMem}\ \isavar{sAll}\ \isavar{W}\ \isavar{HS}\ \isavar{ent}}%
}%
\SNIP{Hybrids-Paper-Statements:thm:gzfW-fin-def-0}{%
\isakeywordONE{thm}\isamarkupfalse%
\ gzfW{\isacharunderscore}{\kern0pt}fin{\isacharunderscore}{\kern0pt}def%
\isanewline%
}%
\SNIP{Hybrids-Paper-Statements:thm:gzfW-fin-def-1}{%
\isa{\isaconst{gzfW{\isacharunderscore}{\kern0pt}fin}\ \isavar{sS}\ \isavar{sEq}\ \isavar{sMem}\ \isavar{sAll}\ \isavar{W}\ \isavar{HS}\ \isavar{ent}\ \isavar{sEmp}\ \isavar{sPair}\ \isavar{sUni}\ \isavar{sPow}\ \isavar{sSep}\ \isavar{sRep}\ \isavar{sCh}\ {\isasymequiv}\ \isaconst{gzfW{\isacharunderscore}{\kern0pt}core}\ \isavar{sS}\ \isavar{sEq}\ \isavar{sMem}\ \isavar{sAll}\ \isavar{W}\ \isavar{HS}\ \isavar{ent}\ \isavar{sEmp}\ \isavar{sPair}\ \isavar{sUni}\ \isavar{sPow}\ \isavar{sSep}\ \isavar{sRep}\ \isavar{sCh}\ {\isasymand}\ \isaconst{gsetW{\isacharunderscore}{\kern0pt}found{\isacharunderscore}{\kern0pt}dec}\ \isavar{sS}\ \isavar{sEq}\ \isavar{sMem}\ \isavar{sAll}\ \isavar{W}\ \isavar{HS}\ \isavar{ent}}%
}%
\SNIP{Hybrids-Paper-Statements:thm:gz-lfp-def-0}{%
\isakeywordONE{thm}\isamarkupfalse%
\ gz{\isacharunderscore}{\kern0pt}lfp{\isacharunderscore}{\kern0pt}def%
\isanewline%
}%
\SNIP{Hybrids-Paper-Statements:thm:gz-lfp-def-1}{%
\isa{\isaconst{gz{\isacharunderscore}{\kern0pt}lfp}\ \isavar{mem}\ \isavar{memp}\ \isavar{mpair}\ \isavar{muni}\ \isavar{mpow}\ \isavar{mrep}\ \isavar{msep}\ \isavar{momg}\ \isavar{mch}\ \isavar{gzh}\ \isavar{gzv}\ {\isasymequiv}\ \isaconst{gz{\isacharunderscore}{\kern0pt}fp}\ \isavar{mem}\ \isavar{memp}\ \isavar{mpair}\ \isavar{muni}\ \isavar{mpow}\ \isavar{mrep}\ \isavar{msep}\ \isavar{momg}\ \isavar{mch}\ \isavar{gzh}\ \isavar{gzv}\ {\isasymand}\ \isaconst{gz{\isacharunderscore}{\kern0pt}lfp{\isacharunderscore}{\kern0pt}axioms}\ \isavar{mem}\ \isavar{memp}\ \isavar{mpair}\ \isavar{muni}\ \isavar{mpow}\ \isavar{mrep}\ \isavar{msep}\ \isavar{momg}\ \isavar{mch}\ \isavar{gzh}\ \isavar{gzv}}%
}%
\SNIP{Hybrids-Paper-Statements:thm:gz-lfp-axioms-def-0}{%
\isakeywordONE{thm}\isamarkupfalse%
\ gz{\isacharunderscore}{\kern0pt}lfp{\isacharunderscore}{\kern0pt}axioms{\isacharunderscore}{\kern0pt}def%
\isanewline%
}%
\SNIP{Hybrids-Paper-Statements:thm:gz-lfp-axioms-def-1}{%
\isa{\isaconst{gz{\isacharunderscore}{\kern0pt}lfp{\isacharunderscore}{\kern0pt}axioms}\ \isavar{mem}\ \isavar{memp}\ \isavar{mpair}\ \isavar{muni}\ \isavar{mpow}\ \isavar{mrep}\ \isavar{msep}\ \isavar{momg}\ \isavar{mch}\ \isavar{gzh}\ \isavar{gzv}\ {\isasymequiv}\ {\isacharparenleft}{\kern0pt}{\isasymforall}\isabound{H}\ \isabound{V}\ \isabound{{\isasymrho}}\ \isabound{t}\ \isabound{w}{\isachardot}{\kern0pt}\ {\isacharparenleft}{\kern0pt}{\isasymforall}\isabound{{\isasymrho}}\ \isabound{t}\ \isabound{w}{\isachardot}{\kern0pt}\ \isaconst{gzf{\isacharunderscore}{\kern0pt}frm{\isachardot}{\kern0pt}gzOpH}\ \isabound{H}\ \isabound{V}\ \isabound{{\isasymrho}}\ \isabound{t}\ \isabound{w}\ {\isasymlongrightarrow}\ \isabound{H}\ \isabound{{\isasymrho}}\ \isabound{t}\ \isabound{w}{\isacharparenright}{\kern0pt}\ {\isasymlongrightarrow}\ {\isacharparenleft}{\kern0pt}{\isasymforall}\isabound{{\isasymrho}}\ \isabound{t}\ \isabound{r}{\isachardot}{\kern0pt}\ \isaconst{gzf{\isacharunderscore}{\kern0pt}frm{\isachardot}{\kern0pt}gzOpV}\ \isavar{mem}\ \isavar{memp}\ \isavar{mpair}\ \isavar{muni}\ \isavar{mpow}\ \isavar{mrep}\ \isavar{msep}\ \isavar{momg}\ \isavar{mch}\ \isabound{H}\ \isabound{V}\ \isabound{{\isasymrho}}\ \isabound{t}\ \isabound{r}\ {\isasymlongrightarrow}\ \isabound{V}\ \isabound{{\isasymrho}}\ \isabound{t}\ \isabound{r}{\isacharparenright}{\kern0pt}\ {\isasymlongrightarrow}\ \isavar{gzh}\ \isabound{{\isasymrho}}\ \isabound{t}\ \isabound{w}\ {\isasymlongrightarrow}\ \isabound{H}\ \isabound{{\isasymrho}}\ \isabound{t}\ \isabound{w}{\isacharparenright}{\kern0pt}\ {\isasymand}\ {\isacharparenleft}{\kern0pt}{\isasymforall}\isabound{H}\ \isabound{V}\ \isabound{{\isasymrho}}\ \isabound{t}\ \isabound{r}{\isachardot}{\kern0pt}\ {\isacharparenleft}{\kern0pt}{\isasymforall}\isabound{{\isasymrho}}\ \isabound{t}\ \isabound{w}{\isachardot}{\kern0pt}\ \isaconst{gzf{\isacharunderscore}{\kern0pt}frm{\isachardot}{\kern0pt}gzOpH}\ \isabound{H}\ \isabound{V}\ \isabound{{\isasymrho}}\ \isabound{t}\ \isabound{w}\ {\isasymlongrightarrow}\ \isabound{H}\ \isabound{{\isasymrho}}\ \isabound{t}\ \isabound{w}{\isacharparenright}{\kern0pt}\ {\isasymlongrightarrow}\ {\isacharparenleft}{\kern0pt}{\isasymforall}\isabound{{\isasymrho}}\ \isabound{t}\ \isabound{r}{\isachardot}{\kern0pt}\ \isaconst{gzf{\isacharunderscore}{\kern0pt}frm{\isachardot}{\kern0pt}gzOpV}\ \isavar{mem}\ \isavar{memp}\ \isavar{mpair}\ \isavar{muni}\ \isavar{mpow}\ \isavar{mrep}\ \isavar{msep}\ \isavar{momg}\ \isavar{mch}\ \isabound{H}\ \isabound{V}\ \isabound{{\isasymrho}}\ \isabound{t}\ \isabound{r}\ {\isasymlongrightarrow}\ \isabound{V}\ \isabound{{\isasymrho}}\ \isabound{t}\ \isabound{r}{\isacharparenright}{\kern0pt}\ {\isasymlongrightarrow}\ \isavar{gzv}\ \isabound{{\isasymrho}}\ \isabound{t}\ \isabound{r}\ {\isasymlongrightarrow}\ \isabound{V}\ \isabound{{\isasymrho}}\ \isabound{t}\ \isabound{r}{\isacharparenright}{\kern0pt}}%
}%
\SNIP{Hybrids-Paper-Statements:thm:gsetW-sep-def-0}{%
\isakeywordONE{thm}\isamarkupfalse%
\ gsetW{\isacharunderscore}{\kern0pt}sep{\isacharunderscore}{\kern0pt}def%
\isanewline%
}%
\SNIP{Hybrids-Paper-Statements:thm:gsetW-sep-def-1}{%
\isa{\isaconst{gsetW{\isacharunderscore}{\kern0pt}sep}\ \isavar{sS}\ \isavar{sEq}\ \isavar{sMem}\ \isavar{sAll}\ \isavar{W}\ \isavar{HS}\ \isavar{ent}\ \isavar{sSep}\ {\isasymequiv}\ \isaconst{gsetW}\ \isavar{sS}\ \isavar{sEq}\ \isavar{sMem}\ \isavar{sAll}\ \isavar{W}\ \isavar{HS}\ \isavar{ent}\ {\isasymand}\ \isaconst{gsetW{\isacharunderscore}{\kern0pt}sep{\isacharunderscore}{\kern0pt}axioms}\ \isavar{sS}\ \isavar{sMem}\ \isavar{sAll}\ \isavar{W}\ \isavar{ent}\ \isavar{sSep}}%
}%
\SNIP{Hybrids-Paper-Statements:thm:gsetW-sep-axioms-def-0}{%
\isakeywordONE{thm}\isamarkupfalse%
\ gsetW{\isacharunderscore}{\kern0pt}sep{\isacharunderscore}{\kern0pt}axioms{\isacharunderscore}{\kern0pt}def%
\isanewline%
}%
\SNIP{Hybrids-Paper-Statements:thm:gsetW-sep-axioms-def-1}{%
\isa{\isaconst{gsetW{\isacharunderscore}{\kern0pt}sep{\isacharunderscore}{\kern0pt}axioms}\ \isavar{sS}\ \isavar{sMem}\ \isavar{sAll}\ \isavar{W}\ \isavar{ent}\ \isavar{sSep}\ {\isasymequiv}\ {\isacharparenleft}{\kern0pt}{\isacharparenleft}{\kern0pt}{\isasymforall}\isabound{g}\ \isabound{a}\ \isabound{f}{\isachardot}{\kern0pt}\ \isabound{g}\ {\isasymdownharpoonleft}\ \isavar{sSep}\ \isabound{a}\ \isabound{f}\ {\isacharequal}{\kern0pt}\ \isavar{sSep}\ {\isacharparenleft}{\kern0pt}\isabound{g}\ {\isasymdownharpoonleft}\ \isabound{a}{\isacharparenright}{\kern0pt}\ {\isacharparenleft}{\kern0pt}\isabound{g}\ {\isasymdownharpoonleft}\ \isabound{f}{\isacharparenright}{\kern0pt}{\isacharparenright}{\kern0pt}\ {\isasymand}\ {\isacharparenleft}{\kern0pt}{\isasymforall}\isabound{a}\ \isabound{f}{\isachardot}{\kern0pt}\ \isavar{W}\ {\isacharparenleft}{\kern0pt}\isavar{sSep}\ \isabound{a}\ \isabound{f}{\isacharparenright}{\kern0pt}\ {\isacharequal}{\kern0pt}\ {\isacharparenleft}{\kern0pt}\isavar{W}\ \isabound{a}\ {\isasymand}\ \isavar{W}\ \isabound{f}{\isacharparenright}{\kern0pt}{\isacharparenright}{\kern0pt}{\isacharparenright}{\kern0pt}\ {\isasymand}\ {\isacharparenleft}{\kern0pt}{\isasymforall}\isabound{{\isasymGamma}}\ \isabound{a}\ \isabound{f}{\isachardot}{\kern0pt}\ \isavar{ent}\ \isabound{{\isasymGamma}}\ {\isacharparenleft}{\kern0pt}\isavar{sS}\ \isabound{a}{\isacharparenright}{\kern0pt}\ {\isasymlongrightarrow}\ \isavar{ent}\ \isabound{{\isasymGamma}}\ {\isacharparenleft}{\kern0pt}\isaconst{gset{\isacharunderscore}{\kern0pt}ops{\isachardot}{\kern0pt}sBall}\ \isavar{sMem}\ \isavar{sAll}\ \isabound{a}\ {\isacharparenleft}{\kern0pt}\isactrlbold {\isasymlambda}\isaconst{rga{\isachardot}{\kern0pt}trmTypeBool}\ {\isacharparenleft}{\kern0pt}\isaconst{rga{\isachardot}{\kern0pt}trmApp}\ {\isacharparenleft}{\kern0pt}{\isasymupharpoonleft}\isabound{f}{\isacharparenright}{\kern0pt}\ \isactrlbold v\isactrlsub {\isadigit{0}}{\isacharparenright}{\kern0pt}{\isacharparenright}{\kern0pt}{\isacharparenright}{\kern0pt}\ {\isasymlongrightarrow}\ \isavar{ent}\ \isabound{{\isasymGamma}}\ {\isacharparenleft}{\kern0pt}\isavar{sS}\ {\isacharparenleft}{\kern0pt}\isavar{sSep}\ \isabound{a}\ \isabound{f}{\isacharparenright}{\kern0pt}{\isacharparenright}{\kern0pt}{\isacharparenright}{\kern0pt}\ {\isasymand}\ {\isacharparenleft}{\kern0pt}{\isasymforall}\isabound{{\isasymGamma}}\ \isabound{a}\ \isabound{f}\ \isabound{x}{\isachardot}{\kern0pt}\ \isavar{ent}\ \isabound{{\isasymGamma}}\ {\isacharparenleft}{\kern0pt}\isavar{sS}\ \isabound{a}{\isacharparenright}{\kern0pt}\ {\isasymlongrightarrow}\ \isavar{ent}\ \isabound{{\isasymGamma}}\ {\isacharparenleft}{\kern0pt}\isaconst{gset{\isacharunderscore}{\kern0pt}ops{\isachardot}{\kern0pt}sBall}\ \isavar{sMem}\ \isavar{sAll}\ \isabound{a}\ {\isacharparenleft}{\kern0pt}\isactrlbold {\isasymlambda}\isaconst{rga{\isachardot}{\kern0pt}trmTypeBool}\ {\isacharparenleft}{\kern0pt}\isaconst{rga{\isachardot}{\kern0pt}trmApp}\ {\isacharparenleft}{\kern0pt}{\isasymupharpoonleft}\isabound{f}{\isacharparenright}{\kern0pt}\ \isactrlbold v\isactrlsub {\isadigit{0}}{\isacharparenright}{\kern0pt}{\isacharparenright}{\kern0pt}{\isacharparenright}{\kern0pt}\ {\isasymlongrightarrow}\ \isavar{ent}\ \isabound{{\isasymGamma}}\ {\isacharparenleft}{\kern0pt}\isavar{sMem}\ \isabound{x}\ {\isacharparenleft}{\kern0pt}\isavar{sSep}\ \isabound{a}\ \isabound{f}{\isacharparenright}{\kern0pt}{\isacharparenright}{\kern0pt}\ {\isasymlongrightarrow}\ \isavar{ent}\ \isabound{{\isasymGamma}}\ {\isacharparenleft}{\kern0pt}\isaconst{rga{\isachardot}{\kern0pt}trmAnd}\ {\isacharparenleft}{\kern0pt}\isavar{sMem}\ \isabound{x}\ \isabound{a}{\isacharparenright}{\kern0pt}\ {\isacharparenleft}{\kern0pt}\isaconst{rga{\isachardot}{\kern0pt}trmApp}\ \isabound{f}\ \isabound{x}{\isacharparenright}{\kern0pt}{\isacharparenright}{\kern0pt}{\isacharparenright}{\kern0pt}\ {\isasymand}\ {\isacharparenleft}{\kern0pt}{\isasymforall}\isabound{{\isasymGamma}}\ \isabound{a}\ \isabound{f}\ \isabound{x}{\isachardot}{\kern0pt}\ \isavar{ent}\ \isabound{{\isasymGamma}}\ {\isacharparenleft}{\kern0pt}\isavar{sS}\ \isabound{a}{\isacharparenright}{\kern0pt}\ {\isasymlongrightarrow}\ \isavar{ent}\ \isabound{{\isasymGamma}}\ {\isacharparenleft}{\kern0pt}\isaconst{gset{\isacharunderscore}{\kern0pt}ops{\isachardot}{\kern0pt}sBall}\ \isavar{sMem}\ \isavar{sAll}\ \isabound{a}\ {\isacharparenleft}{\kern0pt}\isactrlbold {\isasymlambda}\isaconst{rga{\isachardot}{\kern0pt}trmTypeBool}\ {\isacharparenleft}{\kern0pt}\isaconst{rga{\isachardot}{\kern0pt}trmApp}\ {\isacharparenleft}{\kern0pt}{\isasymupharpoonleft}\isabound{f}{\isacharparenright}{\kern0pt}\ \isactrlbold v\isactrlsub {\isadigit{0}}{\isacharparenright}{\kern0pt}{\isacharparenright}{\kern0pt}{\isacharparenright}{\kern0pt}\ {\isasymlongrightarrow}\ \isavar{ent}\ \isabound{{\isasymGamma}}\ {\isacharparenleft}{\kern0pt}\isavar{sMem}\ \isabound{x}\ \isabound{a}{\isacharparenright}{\kern0pt}\ {\isasymlongrightarrow}\ \isavar{ent}\ \isabound{{\isasymGamma}}\ {\isacharparenleft}{\kern0pt}\isaconst{rga{\isachardot}{\kern0pt}trmApp}\ \isabound{f}\ \isabound{x}{\isacharparenright}{\kern0pt}\ {\isasymlongrightarrow}\ \isavar{ent}\ \isabound{{\isasymGamma}}\ {\isacharparenleft}{\kern0pt}\isavar{sMem}\ \isabound{x}\ {\isacharparenleft}{\kern0pt}\isavar{sSep}\ \isabound{a}\ \isabound{f}{\isacharparenright}{\kern0pt}{\isacharparenright}{\kern0pt}{\isacharparenright}{\kern0pt}}%
}%
\SNIP{Hybrids-Paper-Statements:thm:gzfW-hf-def-0}{%
\isakeywordONE{thm}\isamarkupfalse%
\ gzfW{\isacharunderscore}{\kern0pt}hf{\isacharunderscore}{\kern0pt}def%
\isanewline%
}%
\SNIP{Hybrids-Paper-Statements:thm:gzfW-hf-def-1}{%
\isa{\isaconst{gzfW{\isacharunderscore}{\kern0pt}hf}\ \isavar{sS}\ \isavar{sEq}\ \isavar{sMem}\ \isavar{sAll}\ \isavar{W}\ \isavar{HS}\ \isavar{ent}\ \isavar{sEmp}\ \isavar{sPair}\ \isavar{sUni}\ \isavar{sPow}\ \isavar{sSep}\ \isavar{sRep}\ \isavar{sCh}\ {\isasymequiv}\ \isaconst{gzfW{\isacharunderscore}{\kern0pt}hf{\isacharunderscore}{\kern0pt}minus}\ \isavar{sS}\ \isavar{sEq}\ \isavar{sMem}\ \isavar{sAll}\ \isavar{W}\ \isavar{HS}\ \isavar{ent}\ \isavar{sEmp}\ \isavar{sPair}\ \isavar{sUni}\ \isavar{sPow}\ \isavar{sSep}\ \isavar{sRep}\ \isavar{sCh}\ {\isasymand}\ \isaconst{gsetW{\isacharunderscore}{\kern0pt}sati}\ \isavar{sS}\ \isavar{sEq}\ \isavar{sMem}\ \isavar{sAll}\ \isavar{W}\ \isavar{HS}\ \isavar{ent}}%
}%
\SNIP{Hybrids-Paper-Statements:thm:gzaW-ac-def-0}{%
\isakeywordONE{thm}\isamarkupfalse%
\ gzaW{\isacharunderscore}{\kern0pt}ac{\isacharunderscore}{\kern0pt}def%
\isanewline%
}%
\SNIP{Hybrids-Paper-Statements:thm:gzaW-ac-def-1}{%
\isa{\isaconst{gzaW{\isacharunderscore}{\kern0pt}ac}\ \isavar{sS}\ \isavar{sEq}\ \isavar{sMem}\ \isavar{sAll}\ \isavar{W}\ \isavar{HS}\ \isavar{ent}\ \isavar{sEmp}\ \isavar{sRep}\ \isavar{sCh}\ {\isasymequiv}\ {\isacharparenleft}{\kern0pt}\isaconst{gsetW{\isacharunderscore}{\kern0pt}empty}\ \isavar{sS}\ \isavar{sEq}\ \isavar{sMem}\ \isavar{sAll}\ \isavar{W}\ \isavar{HS}\ \isavar{ent}\ \isavar{sEmp}\ {\isasymand}\ \isaconst{gsetW{\isacharunderscore}{\kern0pt}rep}\ \isavar{sS}\ \isavar{sEq}\ \isavar{sMem}\ \isavar{sAll}\ \isavar{W}\ \isavar{HS}\ \isavar{ent}\ \isavar{sRep}{\isacharparenright}{\kern0pt}\ {\isasymand}\ \isaconst{gsetW{\isacharunderscore}{\kern0pt}choice}\ \isavar{sS}\ \isavar{sEq}\ \isavar{sMem}\ \isavar{sAll}\ \isavar{W}\ \isavar{HS}\ \isavar{ent}\ \isavar{sCh}\ {\isasymand}\ \isaconst{gsetW{\isacharunderscore}{\kern0pt}conv}\ \isavar{sS}\ \isavar{sEq}\ \isavar{sMem}\ \isavar{sAll}\ \isavar{W}\ \isavar{HS}\ \isavar{ent}}%
}%
\SNIP{Hybrids-Paper-Statements:thm:gzcm-model1-core-def-0}{%
\isakeywordONE{thm}\isamarkupfalse%
\ gzcm{\isacharunderscore}{\kern0pt}model{\isadigit{1}}{\isacharunderscore}{\kern0pt}core{\isacharunderscore}{\kern0pt}def%
\isanewline%
}%
\SNIP{Hybrids-Paper-Statements:thm:gzcm-model1-core-def-1}{%
\isa{\isaconst{gzcm{\isacharunderscore}{\kern0pt}model{\isadigit{1}}{\isacharunderscore}{\kern0pt}core}\ \isavar{mem}\ \isavar{memp}\ \isavar{mpair}\ \isavar{muni}\ \isavar{mpow}\ \isavar{mrep}\ \isavar{msep}\ \isavar{momg}\ \isavar{mch}\ \isavar{gzh}\ \isavar{gzv}\ \isavar{ClsS}\ \isavar{ClsR}\ \isavar{ClsE}\ {\isasymequiv}\ {\isacharparenleft}{\kern0pt}{\isacharparenleft}{\kern0pt}\isaconst{gzcm{\isacharunderscore}{\kern0pt}lfp}\ \isavar{mem}\ \isavar{memp}\ \isavar{mpair}\ \isavar{muni}\ \isavar{mpow}\ \isavar{mrep}\ \isavar{msep}\ \isavar{momg}\ \isavar{mch}\ \isavar{gzh}\ \isavar{gzv}\ \isavar{ClsE}\ {\isasymand}\ \isaconst{gzcm{\isacharunderscore}{\kern0pt}cls}\ \isavar{mem}\ \isavar{gzv}\ \isavar{ClsS}\ \isavar{ClsR}{\isacharparenright}{\kern0pt}\ {\isasymand}\ \isaconst{gzcm{\isacharunderscore}{\kern0pt}set}\ \isavar{mem}\ \isavar{mrep}\ \isavar{msep}\ \isavar{mch}\ \isavar{ClsS}\ \isavar{ClsR}\ {\isasymand}\ \isaconst{zm{\isacharunderscore}{\kern0pt}ext}\ \isavar{mem}{\isacharparenright}{\kern0pt}\ {\isasymand}\ {\isacharparenleft}{\kern0pt}\isaconst{zm{\isacharunderscore}{\kern0pt}empty}\ \isavar{mem}\ \isavar{memp}\ {\isasymand}\ \isaconst{zm{\isacharunderscore}{\kern0pt}pair}\ \isavar{mem}\ \isavar{mpair}{\isacharparenright}{\kern0pt}\ {\isasymand}\ \isaconst{zm{\isacharunderscore}{\kern0pt}union}\ \isavar{mem}\ \isavar{muni}\ {\isasymand}\ \isaconst{zm{\isacharunderscore}{\kern0pt}pow}\ \isavar{mem}\ \isavar{mpow}}%
}%
\SNIP{Hybrids-Paper-Statements:thm:gzf-evalO-def-0}{%
\isakeywordONE{thm}\isamarkupfalse%
\ gzf{\isacharunderscore}{\kern0pt}evalO{\isacharunderscore}{\kern0pt}def%
\isanewline%
}%
\SNIP{Hybrids-Paper-Statements:thm:gzf-evalO-def-1}{%
\isa{\isaconst{gzf{\isacharunderscore}{\kern0pt}evalO}\ \isavar{mem}\ \isavar{memp}\ \isavar{mpair}\ \isavar{muni}\ \isavar{mpow}\ \isavar{mrep}\ \isavar{msep}\ \isavar{momg}\ \isavar{mch}\ \isavar{gzh}\ \isavar{gzv}\ {\isasymequiv}\ \isaconst{gzf{\isacharunderscore}{\kern0pt}evalA}\ \isavar{mem}\ \isavar{memp}\ \isavar{mpair}\ \isavar{muni}\ \isavar{mpow}\ \isavar{mrep}\ \isavar{msep}\ \isavar{momg}\ \isavar{mch}\ \isavar{gzh}\ \isavar{gzv}\ {\isasymand}\ \isaconst{gzf{\isacharunderscore}{\kern0pt}evalO{\isacharunderscore}{\kern0pt}axioms}\ \isavar{gzv}}%
}%
\SNIP{Hybrids-Paper-Statements:thm:gzf-evalO-axioms-def-0}{%
\isakeywordONE{thm}\isamarkupfalse%
\ gzf{\isacharunderscore}{\kern0pt}evalO{\isacharunderscore}{\kern0pt}axioms{\isacharunderscore}{\kern0pt}def%
\isanewline%
}%
\SNIP{Hybrids-Paper-Statements:thm:gzf-evalO-axioms-def-1}{%
\isa{\isaconst{gzf{\isacharunderscore}{\kern0pt}evalO{\isacharunderscore}{\kern0pt}axioms}\ \isavar{gzv}\ {\isasymequiv}\ {\isasymforall}\isabound{{\isasymrho}}\ \isabound{t}\ \isabound{r}{\isachardot}{\kern0pt}\ \isavar{gzv}\ \isabound{{\isasymrho}}\ \isabound{t}\ {\isacharparenleft}{\kern0pt}\isaconst{VN}\ \isabound{r}{\isacharparenright}{\kern0pt}\ {\isasymlongrightarrow}\ \isaconst{rga{\isachardot}{\kern0pt}wft}\ \isabound{t}\ {\isasymlongrightarrow}\ \isaconst{Syntax{\isacharunderscore}{\kern0pt}Term{\isachardot}{\kern0pt}closed}\ \isabound{t}\ {\isasymlongrightarrow}\ \isaconst{rga{\isachardot}{\kern0pt}omv}\ \isabound{t}\ \isabound{r}}%
}%
\SNIP{Hybrids-Paper-Statements:thm:rim-host-def-0}{%
\isakeywordONE{thm}\isamarkupfalse%
\ rim{\isacharunderscore}{\kern0pt}host{\isacharunderscore}{\kern0pt}def%
\isanewline%
}%
\SNIP{Hybrids-Paper-Statements:thm:rim-host-def-1}{%
\isa{\isaconst{rim{\isacharunderscore}{\kern0pt}host}\ \isavar{W}\ \isavar{HS}\ \isavar{ent}\ \isavar{adm}\ \isavar{imp}\ {\isasymequiv}\ \isaconst{rim{\isacharunderscore}{\kern0pt}kit}\ \isavar{W}\ \isavar{HS}\ \isavar{ent}\ {\isasymand}\ \isaconst{gcalc{\isacharunderscore}{\kern0pt}sig{\isacharunderscore}{\kern0pt}nind}\ \isavar{W}\ \isavar{HS}\ \isavar{ent}\ {\isasymand}\ \isaconst{rim{\isacharunderscore}{\kern0pt}host{\isacharunderscore}{\kern0pt}axioms}\ \isavar{W}\ \isavar{ent}\ \isavar{adm}\ \isavar{imp}}%
}%
\SNIP{Hybrids-Paper-Statements:thm:rim-host-axioms-def+1-0}{%
\isakeywordONE{thm}\isamarkupfalse%
\ rim{\isacharunderscore}{\kern0pt}host{\isacharunderscore}{\kern0pt}axioms{\isacharunderscore}{\kern0pt}def%
\isanewline%
}%
\SNIP{Hybrids-Paper-Statements:thm:rim-host-axioms-def+1-1}{%
\isa{\isaconst{rim{\isacharunderscore}{\kern0pt}host{\isacharunderscore}{\kern0pt}axioms}\ \isavar{W}\ \isavar{ent}\ \isavar{adm}\ \isavar{imp}\ {\isasymequiv}\ {\isacharparenleft}{\kern0pt}{\isacharparenleft}{\kern0pt}{\isasymforall}\isabound{{\isasymsigma}}\ \isabound{X}{\isachardot}{\kern0pt}\ \isavar{adm}\ {\isacharparenleft}{\kern0pt}\isaconst{gms{\isacharunderscore}{\kern0pt}subT}\ \isabound{{\isasymsigma}}\ \isabound{X}{\isacharparenright}{\kern0pt}\ {\isacharequal}{\kern0pt}\ \isavar{adm}\ \isabound{X}{\isacharparenright}{\kern0pt}\ {\isasymand}\ \isaconst{rga{\isachardot}{\kern0pt}rim{\isacharunderscore}{\kern0pt}impS}\ \isavar{imp}{\isacharparenright}{\kern0pt}\ {\isasymand}\ {\isacharparenleft}{\kern0pt}{\isasymforall}\isabound{x}\ \isabound{x{\isacharprime}{\kern0pt}}\ \isabound{w}\ \isabound{es}\ \isabound{b}\ \isabound{D}{\isachardot}{\kern0pt}\ \isavar{W}\ \isabound{x}\ {\isasymlongrightarrow}\ \isavar{W}\ \isabound{x{\isacharprime}{\kern0pt}}\ {\isasymlongrightarrow}\ \isavar{W}\ \isabound{w}\ {\isasymlongrightarrow}\ {\isacharparenleft}{\kern0pt}{\isasymforall}\isabound{e}{\isasymin}\isaconst{set}\ \isabound{es}{\isachardot}{\kern0pt}\ \isavar{W}\ \isabound{e}{\isacharparenright}{\kern0pt}\ {\isasymlongrightarrow}\ \isavar{W}\ \isabound{b}\ {\isasymlongrightarrow}\ \isavar{W}\ {\isacharparenleft}{\kern0pt}\isavar{imp}\ \isabound{D}\ \isabound{x}\ \isabound{x{\isacharprime}{\kern0pt}}\ \isabound{w}\ \isabound{es}\ \isabound{b}{\isacharparenright}{\kern0pt}{\isacharparenright}{\kern0pt}\ {\isasymand}\ {\isacharparenleft}{\kern0pt}{\isasymforall}\isabound{D}\ \isabound{{\isasymGamma}}\ \isabound{x}\ \isabound{x{\isacharprime}{\kern0pt}}\ \isabound{w}\ \isabound{es}\ \isabound{b}{\isachardot}{\kern0pt}\ \isavar{adm}\ \isabound{D}\ {\isasymlongrightarrow}\ \isavar{ent}\ \isabound{{\isasymGamma}}\ {\isacharparenleft}{\kern0pt}\isaconst{rga{\isachardot}{\kern0pt}trmNat}\ \isabound{x}{\isacharparenright}{\kern0pt}\ {\isasymlongrightarrow}\ \isavar{ent}\ \isabound{{\isasymGamma}}\ {\isacharparenleft}{\kern0pt}\isaconst{rga{\isachardot}{\kern0pt}trmNat}\ \isabound{x{\isacharprime}{\kern0pt}}{\isacharparenright}{\kern0pt}\ {\isasymlongrightarrow}\ \isavar{ent}\ \isabound{{\isasymGamma}}\ {\isacharparenleft}{\kern0pt}\isaconst{rga{\isachardot}{\kern0pt}trmNat}\ \isabound{w}{\isacharparenright}{\kern0pt}\ {\isasymlongrightarrow}\ {\isacharparenleft}{\kern0pt}{\isasymforall}\isabound{e}{\isasymin}\isaconst{set}\ \isabound{es}{\isachardot}{\kern0pt}\ \isavar{ent}\ \isabound{{\isasymGamma}}\ {\isacharparenleft}{\kern0pt}\isaconst{rga{\isachardot}{\kern0pt}trmNat}\ \isabound{e}{\isacharparenright}{\kern0pt}{\isacharparenright}{\kern0pt}\ {\isasymlongrightarrow}\ \isavar{ent}\ {\isacharparenleft}{\kern0pt}\isaconst{rga{\isachardot}{\kern0pt}rim{\isacharunderscore}{\kern0pt}hyp}\ \isavar{imp}\ \isabound{D}\ \isaconst{gmsV}\ \isabound{es}\ \isabound{x}\ \isabound{x{\isacharprime}{\kern0pt}}\ \isabound{w}\ {\isasymtriangleright}\ \isabound{{\isasymGamma}}{\isacharparenright}{\kern0pt}\ \isabound{b}\ {\isasymlongrightarrow}\ \isavar{ent}\ \isabound{{\isasymGamma}}\ {\isacharparenleft}{\kern0pt}\isavar{imp}\ \isabound{D}\ \isabound{x}\ \isabound{x{\isacharprime}{\kern0pt}}\ \isabound{w}\ \isabound{es}\ \isabound{b}{\isacharparenright}{\kern0pt}{\isacharparenright}{\kern0pt}\ {\isasymand}\ {\isacharparenleft}{\kern0pt}{\isasymforall}\isabound{{\isasymGamma}}\ \isabound{D}\ \isabound{x}\ \isabound{x{\isacharprime}{\kern0pt}}\ \isabound{w}\ \isabound{es}\ \isabound{b}{\isachardot}{\kern0pt}\ \isavar{ent}\ \isabound{{\isasymGamma}}\ {\isacharparenleft}{\kern0pt}\isavar{imp}\ \isabound{D}\ \isabound{x}\ \isabound{x{\isacharprime}{\kern0pt}}\ \isabound{w}\ \isabound{es}\ \isabound{b}{\isacharparenright}{\kern0pt}\ {\isasymlongrightarrow}\ \isavar{ent}\ \isabound{{\isasymGamma}}\ {\isacharparenleft}{\kern0pt}\isaconst{rga{\isachardot}{\kern0pt}rim{\isacharunderscore}{\kern0pt}hyp}\ \isavar{imp}\ \isabound{D}\ \isaconst{gmsV}\ \isabound{es}\ \isabound{x}\ \isabound{x{\isacharprime}{\kern0pt}}\ \isabound{w}{\isacharparenright}{\kern0pt}\ {\isasymlongrightarrow}\ \isavar{W}\ \isabound{b}\ {\isasymlongrightarrow}\ \isavar{ent}\ \isabound{{\isasymGamma}}\ \isabound{b}{\isacharparenright}{\kern0pt}}%
}%
\SNIP{Hybrids-Paper-Statements:thm:gcalc-sig-nind-def-0}{%
\isakeywordONE{thm}\isamarkupfalse%
\ gcalc{\isacharunderscore}{\kern0pt}sig{\isacharunderscore}{\kern0pt}nind{\isacharunderscore}{\kern0pt}def%
\isanewline%
}%
\SNIP{Hybrids-Paper-Statements:thm:gcalc-sig-nind-def-1}{%
\isa{\isaconst{gcalc{\isacharunderscore}{\kern0pt}sig{\isacharunderscore}{\kern0pt}nind}\ \isavar{W}\ \isavar{HS}\ \isavar{ent}\ {\isasymequiv}\ \isaconst{gcalc{\isacharunderscore}{\kern0pt}sig}\ \isavar{W}\ \isavar{HS}\ \isavar{ent}\ {\isasymand}\ \isaconst{gcalc{\isacharunderscore}{\kern0pt}sig{\isacharunderscore}{\kern0pt}nind{\isacharunderscore}{\kern0pt}axioms}\ \isavar{W}\ \isavar{ent}}%
}%
\SNIP{Hybrids-Paper-Statements:thm:gcalc-sig-nind-axioms-def-0}{%
\isakeywordONE{thm}\isamarkupfalse%
\ gcalc{\isacharunderscore}{\kern0pt}sig{\isacharunderscore}{\kern0pt}nind{\isacharunderscore}{\kern0pt}axioms{\isacharunderscore}{\kern0pt}def%
\isanewline%
}%
\SNIP{Hybrids-Paper-Statements:thm:gcalc-sig-nind-axioms-def-1}{%
\isa{\isaconst{gcalc{\isacharunderscore}{\kern0pt}sig{\isacharunderscore}{\kern0pt}nind{\isacharunderscore}{\kern0pt}axioms}\ \isavar{W}\ \isavar{ent}\ {\isasymequiv}\ {\isasymforall}\isabound{{\isasymGamma}}\ \isabound{i}\ \isabound{c}\ \isabound{a}{\isachardot}{\kern0pt}\ \isavar{ent}\ \isabound{{\isasymGamma}}\ {\isacharparenleft}{\kern0pt}{\isacharbrackleft}{\kern0pt}\isabound{i}{\isasymZpinj}\isaconst{rga{\isachardot}{\kern0pt}trm{\isadigit{0}}}{\isacharbrackright}{\kern0pt}\isabound{c}{\isacharparenright}{\kern0pt}\ {\isasymlongrightarrow}\ \isavar{ent}\ {\isacharparenleft}{\kern0pt}\isaconst{rga{\isachardot}{\kern0pt}trmNat}\ {\isacharparenleft}{\kern0pt}\isaconst{trmVar}\ \isabound{i}{\isacharparenright}{\kern0pt}\ {\isasymtriangleright}\ \isabound{c}\ {\isasymtriangleright}\ \isabound{{\isasymGamma}}{\isacharparenright}{\kern0pt}\ {\isacharparenleft}{\kern0pt}{\isacharbrackleft}{\kern0pt}\isabound{i}{\isasymZpinj}\isaconst{rga{\isachardot}{\kern0pt}trmSuc}\ {\isacharparenleft}{\kern0pt}\isaconst{trmVar}\ \isabound{i}{\isacharparenright}{\kern0pt}{\isacharbrackright}{\kern0pt}\isabound{c}{\isacharparenright}{\kern0pt}\ {\isasymlongrightarrow}\ \isavar{ent}\ \isabound{{\isasymGamma}}\ {\isacharparenleft}{\kern0pt}\isaconst{rga{\isachardot}{\kern0pt}trmNat}\ \isabound{a}{\isacharparenright}{\kern0pt}\ {\isasymlongrightarrow}\ \isavar{W}\ \isabound{c}\ {\isasymlongrightarrow}\ {\isasymnot}\ \isaconst{free}\ \isabound{i}\ \isabound{{\isasymGamma}}\ {\isasymlongrightarrow}\ \isavar{ent}\ \isabound{{\isasymGamma}}\ {\isacharparenleft}{\kern0pt}{\isacharbrackleft}{\kern0pt}\isabound{i}{\isasymZpinj}\isabound{a}{\isacharbrackright}{\kern0pt}\isabound{c}{\isacharparenright}{\kern0pt}}%
}%
\SNIP{Hybrids-Paper-Statements:thm:prf-derives-primrec-def-0}{%
\isakeywordONE{thm}\isamarkupfalse%
\ prf{\isacharunderscore}{\kern0pt}derives{\isacharunderscore}{\kern0pt}primrec{\isacharunderscore}{\kern0pt}def%
\isanewline%
}%
\SNIP{Hybrids-Paper-Statements:thm:prf-derives-primrec-def-1}{%
\isa{\isaconst{prf{\isacharunderscore}{\kern0pt}derives{\isacharunderscore}{\kern0pt}primrec}\ \isavar{derives}\ {\isasymequiv}\ {\isasymforall}\isabound{P}\ \isabound{H}\ \isabound{c}{\isachardot}{\kern0pt}\ \isaconst{n{\isadigit{2}}pr}\ {\isacharparenleft}{\kern0pt}{\isasymlambda}\isabound{x}\ \isabound{y}{\isachardot}{\kern0pt}\ {\isasymlbrace}\isabound{P}\ \isabound{x}\ \isabound{y}{\isasymrbrace}{\isacharparenright}{\kern0pt}\ {\isasymlongrightarrow}\ \isaconst{n{\isadigit{2}}pr}\ {\isacharparenleft}{\kern0pt}{\isasymlambda}\isabound{x}\ \isabound{y}{\isachardot}{\kern0pt}\ {\isasymlbrace}\isabound{H}\ \isabound{x}\ \isabound{y}{\isasymrbrace}{\isacharparenright}{\kern0pt}\ {\isasymlongrightarrow}\ \isaconst{n{\isadigit{2}}pr}\ {\isacharparenleft}{\kern0pt}{\isasymlambda}\isabound{x}\ \isabound{y}{\isachardot}{\kern0pt}\ {\isasymlbrace}\isabound{c}\ \isabound{x}\ \isabound{y}{\isasymrbrace}{\isacharparenright}{\kern0pt}\ {\isasymlongrightarrow}\ \isaconst{n{\isadigit{2}}pr}\ {\isacharparenleft}{\kern0pt}{\isasymlambda}\isabound{x}\ \isabound{y}{\isachardot}{\kern0pt}\ {\isasymlbrace}\isavar{derives}\ {\isacharparenleft}{\kern0pt}\isabound{P}\ \isabound{x}\ \isabound{y}{\isacharparenright}{\kern0pt}\ {\isacharparenleft}{\kern0pt}\isabound{H}\ \isabound{x}\ \isabound{y}{\isacharparenright}{\kern0pt}\ {\isacharparenleft}{\kern0pt}\isabound{c}\ \isabound{x}\ \isabound{y}{\isacharparenright}{\kern0pt}{\isasymrbrace}{\isacharparenright}{\kern0pt}}%
}%
\SNIP{Hybrids-Paper-Statements:thm:zf-syntax-def-0}{%
\isakeywordONE{thm}\isamarkupfalse%
\ zf{\isacharunderscore}{\kern0pt}syntax{\isacharunderscore}{\kern0pt}def%
\isanewline%
}%
\SNIP{Hybrids-Paper-Statements:thm:zf-syntax-def-1}{%
\isa{\isaconst{zf{\isacharunderscore}{\kern0pt}syntax}\ \isavar{oprNeg}\ \isavar{oprOr}\ \isavar{oprEq}\ \isavar{oprIn}\ \isavar{oprAll}\ {\isasymequiv}\ \isaconst{distinct}\ {\isacharbrackleft}{\kern0pt}\isavar{oprNeg}{\isacharcomma}{\kern0pt}\ \isavar{oprOr}{\isacharcomma}{\kern0pt}\ \isavar{oprEq}{\isacharcomma}{\kern0pt}\ \isavar{oprIn}{\isacharcomma}{\kern0pt}\ \isavar{oprAll}{\isacharbrackright}{\kern0pt}}%
}%
\SNIP{Hybrids-Paper-Statements:thm:prf-cl-struct-def-0}{%
\isakeywordONE{thm}\isamarkupfalse%
\ prf{\isacharunderscore}{\kern0pt}cl{\isacharunderscore}{\kern0pt}struct{\isacharunderscore}{\kern0pt}def%
\isanewline%
}%
\SNIP{Hybrids-Paper-Statements:thm:prf-cl-struct-def-1}{%
\isa{\isaconst{prf{\isacharunderscore}{\kern0pt}cl{\isacharunderscore}{\kern0pt}struct}\ \isavar{wff}\ \isavar{derives}\ {\isasymequiv}\ {\isacharparenleft}{\kern0pt}{\isasymforall}\isabound{a}\ \isabound{P}\ \isabound{{\isasymGamma}}{\isachardot}{\kern0pt}\ \isavar{wff}\ \isabound{a}\ {\isasymlongrightarrow}\ \isavar{derives}\ \isabound{P}\ {\isacharparenleft}{\kern0pt}\isabound{a}\ {\isasymtriangleright}\ \isabound{{\isasymGamma}}{\isacharparenright}{\kern0pt}\ \isabound{a}{\isacharparenright}{\kern0pt}\ {\isasymand}\ {\isacharparenleft}{\kern0pt}{\isasymforall}\isabound{{\isasymGamma}}\ \isabound{c}\ \isabound{P}\ \isabound{a}{\isachardot}{\kern0pt}\ \isabound{P}\ {\isasymC}{\isasymlbrakk}\isabound{{\isasymGamma}}\ {\isasymturnstile}\ \isabound{c}{\isasymrbrakk}\ {\isasymlongrightarrow}\ \isavar{derives}\ \isabound{P}\ {\isacharparenleft}{\kern0pt}\isabound{a}\ {\isasymtriangleright}\ \isabound{{\isasymGamma}}{\isacharparenright}{\kern0pt}\ \isabound{c}{\isacharparenright}{\kern0pt}}%
}%
\SNIP{Hybrids-Paper-Statements:thm:prf-derives-subm-def-0}{%
\isakeywordONE{thm}\isamarkupfalse%
\ prf{\isacharunderscore}{\kern0pt}derives{\isacharunderscore}{\kern0pt}subm{\isacharunderscore}{\kern0pt}def%
\isanewline%
}%
\SNIP{Hybrids-Paper-Statements:thm:prf-derives-subm-def-1}{%
\isa{\isaconst{prf{\isacharunderscore}{\kern0pt}derives{\isacharunderscore}{\kern0pt}subm}\ \isavar{derives}\ {\isasymequiv}\ {\isasymforall}\isabound{H}\ \isabound{c}\ \isabound{P}\ \isabound{M}{\isachardot}{\kern0pt}\ \isabound{P}\ {\isasymC}{\isasymlbrakk}\isabound{H}\ {\isasymturnstile}\ \isabound{c}{\isasymrbrakk}\ {\isasymlongrightarrow}\ \isavar{derives}\ \isabound{P}\ {\isacharparenleft}{\kern0pt}\isabound{M}\ {\isasymdownharpoonright}\ \isabound{H}{\isacharparenright}{\kern0pt}\ {\isacharparenleft}{\kern0pt}\isabound{M}\ {\isasymdownharpoonright}\ \isabound{c}{\isacharparenright}{\kern0pt}}%
}%
\SNIP{Hybrids-Paper-Statements:thm:prf-derives-mono-def-0}{%
\isakeywordONE{thm}\isamarkupfalse%
\ prf{\isacharunderscore}{\kern0pt}derives{\isacharunderscore}{\kern0pt}mono{\isacharunderscore}{\kern0pt}def%
\isanewline%
}%
\SNIP{Hybrids-Paper-Statements:thm:prf-derives-mono-def-1}{%
\isa{\isaconst{prf{\isacharunderscore}{\kern0pt}derives{\isacharunderscore}{\kern0pt}mono}\ \isavar{derives}\ {\isasymequiv}\ {\isasymforall}\isabound{P}\ \isabound{P{\isacharprime}{\kern0pt}}\ \isabound{H}\ \isabound{c}{\isachardot}{\kern0pt}\ \isaconst{set}\ \isabound{P}\ {\isasymsubseteq}\ \isaconst{set}\ \isabound{P{\isacharprime}{\kern0pt}}\ {\isasymlongrightarrow}\ \isavar{derives}\ \isabound{P}\ \isabound{H}\ \isabound{c}\ {\isasymlongrightarrow}\ \isavar{derives}\ \isabound{P{\isacharprime}{\kern0pt}}\ \isabound{H}\ \isabound{c}}%
}%
\SNIP{Hybrids-Paper-Statements:thm:gms-tgt-def-0}{%
\isakeywordONE{thm}\isamarkupfalse%
\ gms{\isacharunderscore}{\kern0pt}tgt{\isacharunderscore}{\kern0pt}def%
\isanewline%
}%
\SNIP{Hybrids-Paper-Statements:thm:gms-tgt-def-1}{%
\isa{\isaconst{gms{\isacharunderscore}{\kern0pt}tgt}\ \isavar{sC}\ \isavar{sT}\ \isavar{sTE}\ \isavar{sE}\ \isavar{sEE}\ \isavar{sExt}\ \isavar{sEmp}\ \isavar{stT}\ \isavar{stO}\ \isavar{sVr}\ {\isasymequiv}\ {\isacharparenleft}{\kern0pt}{\isacharparenleft}{\kern0pt}{\isacharparenleft}{\kern0pt}{\isacharparenleft}{\kern0pt}{\isasymforall}\isabound{{\isasymtau}}\ \isabound{i}{\isachardot}{\kern0pt}\ \isavar{stO}\ \isabound{{\isasymtau}}\ {\isacharparenleft}{\kern0pt}\isavar{sVr}\ \isabound{i}{\isacharparenright}{\kern0pt}\ {\isacharequal}{\kern0pt}\ \isabound{{\isasymtau}}\ \isabound{i}{\isacharparenright}{\kern0pt}\ {\isasymand}\ {\isacharparenleft}{\kern0pt}{\isasymforall}\isabound{X}{\isachardot}{\kern0pt}\ \isavar{stT}\ \isavar{sVr}\ \isabound{X}\ {\isacharequal}{\kern0pt}\ \isabound{X}{\isacharparenright}{\kern0pt}{\isacharparenright}{\kern0pt}\ {\isasymand}\ {\isacharparenleft}{\kern0pt}{\isasymforall}\isabound{x}{\isachardot}{\kern0pt}\ \isavar{stO}\ \isavar{sVr}\ \isabound{x}\ {\isacharequal}{\kern0pt}\ \isabound{x}{\isacharparenright}{\kern0pt}\ {\isasymand}\ {\isacharparenleft}{\kern0pt}{\isasymforall}\isabound{{\isasymtau}}\ \isabound{{\isasymnu}}\ \isabound{X}{\isachardot}{\kern0pt}\ \isavar{stT}\ \isabound{{\isasymtau}}\ {\isacharparenleft}{\kern0pt}\isavar{stT}\ \isabound{{\isasymnu}}\ \isabound{X}{\isacharparenright}{\kern0pt}\ {\isacharequal}{\kern0pt}\ \isavar{stT}\ {\isacharparenleft}{\kern0pt}{\isasymlambda}\isabound{i}{\isachardot}{\kern0pt}\ \isavar{stO}\ \isabound{{\isasymtau}}\ {\isacharparenleft}{\kern0pt}\isabound{{\isasymnu}}\ \isabound{i}{\isacharparenright}{\kern0pt}{\isacharparenright}{\kern0pt}\ \isabound{X}{\isacharparenright}{\kern0pt}\ {\isasymand}\ {\isacharparenleft}{\kern0pt}{\isasymforall}\isabound{{\isasymtau}}\ \isabound{{\isasymnu}}\ \isabound{x}{\isachardot}{\kern0pt}\ \isavar{stO}\ \isabound{{\isasymtau}}\ {\isacharparenleft}{\kern0pt}\isavar{stO}\ \isabound{{\isasymnu}}\ \isabound{x}{\isacharparenright}{\kern0pt}\ {\isacharequal}{\kern0pt}\ \isavar{stO}\ {\isacharparenleft}{\kern0pt}{\isasymlambda}\isabound{i}{\isachardot}{\kern0pt}\ \isavar{stO}\ \isabound{{\isasymtau}}\ {\isacharparenleft}{\kern0pt}\isabound{{\isasymnu}}\ \isabound{i}{\isacharparenright}{\kern0pt}{\isacharparenright}{\kern0pt}\ \isabound{x}{\isacharparenright}{\kern0pt}{\isacharparenright}{\kern0pt}\ {\isasymand}\ {\isacharparenleft}{\kern0pt}\isavar{sC}\ \isavar{sEmp}\ {\isasymand}\ {\isacharparenleft}{\kern0pt}{\isasymforall}\isabound{{\isasymDelta}}\ \isabound{X}{\isachardot}{\kern0pt}\ \isavar{sC}\ \isabound{{\isasymDelta}}\ {\isasymlongrightarrow}\ \isavar{sT}\ \isabound{{\isasymDelta}}\ \isabound{X}\ {\isasymlongrightarrow}\ \isavar{sC}\ {\isacharparenleft}{\kern0pt}\isavar{sExt}\ \isabound{X}\ \isabound{{\isasymDelta}}{\isacharparenright}{\kern0pt}{\isacharparenright}{\kern0pt}\ {\isasymand}\ {\isacharparenleft}{\kern0pt}{\isasymforall}\isabound{{\isasymDelta}}\ \isabound{X}{\isachardot}{\kern0pt}\ \isavar{sC}\ \isabound{{\isasymDelta}}\ {\isasymlongrightarrow}\ \isavar{sT}\ \isabound{{\isasymDelta}}\ \isabound{X}\ {\isasymlongrightarrow}\ \isavar{sE}\ {\isacharparenleft}{\kern0pt}\isavar{sExt}\ \isabound{X}\ \isabound{{\isasymDelta}}{\isacharparenright}{\kern0pt}\ {\isacharparenleft}{\kern0pt}\isavar{sVr}\ {\isadigit{0}}{\isacharparenright}{\kern0pt}\ {\isacharparenleft}{\kern0pt}\isavar{stT}\ {\isacharparenleft}{\kern0pt}{\isasymlambda}\isabound{j}{\isachardot}{\kern0pt}\ \isavar{sVr}\ {\isacharparenleft}{\kern0pt}\isaconst{Suc}\ \isabound{j}{\isacharparenright}{\kern0pt}{\isacharparenright}{\kern0pt}\ \isabound{X}{\isacharparenright}{\kern0pt}{\isacharparenright}{\kern0pt}{\isacharparenright}{\kern0pt}\ {\isasymand}\ {\isacharparenleft}{\kern0pt}{\isasymforall}\isabound{{\isasymDelta}}\ \isabound{X}\ \isabound{Y}{\isachardot}{\kern0pt}\ \isavar{sT}\ \isabound{{\isasymDelta}}\ \isabound{X}\ {\isasymlongrightarrow}\ \isavar{sT}\ \isabound{{\isasymDelta}}\ \isabound{Y}\ {\isasymlongrightarrow}\ \isavar{sT}\ {\isacharparenleft}{\kern0pt}\isavar{sExt}\ \isabound{Y}\ \isabound{{\isasymDelta}}{\isacharparenright}{\kern0pt}\ {\isacharparenleft}{\kern0pt}\isavar{stT}\ {\isacharparenleft}{\kern0pt}{\isasymlambda}\isabound{j}{\isachardot}{\kern0pt}\ \isavar{sVr}\ {\isacharparenleft}{\kern0pt}\isaconst{Suc}\ \isabound{j}{\isacharparenright}{\kern0pt}{\isacharparenright}{\kern0pt}\ \isabound{X}{\isacharparenright}{\kern0pt}{\isacharparenright}{\kern0pt}\ {\isasymand}\ {\isacharparenleft}{\kern0pt}{\isasymforall}\isabound{{\isasymDelta}}\ \isabound{X}\ \isabound{X{\isacharprime}{\kern0pt}}\ \isabound{Y}{\isachardot}{\kern0pt}\ \isavar{sTE}\ \isabound{{\isasymDelta}}\ \isabound{X}\ \isabound{X{\isacharprime}{\kern0pt}}\ {\isasymlongrightarrow}\ \isavar{sT}\ \isabound{{\isasymDelta}}\ \isabound{Y}\ {\isasymlongrightarrow}\ \isavar{sTE}\ {\isacharparenleft}{\kern0pt}\isavar{sExt}\ \isabound{Y}\ \isabound{{\isasymDelta}}{\isacharparenright}{\kern0pt}\ {\isacharparenleft}{\kern0pt}\isavar{stT}\ {\isacharparenleft}{\kern0pt}{\isasymlambda}\isabound{j}{\isachardot}{\kern0pt}\ \isavar{sVr}\ {\isacharparenleft}{\kern0pt}\isaconst{Suc}\ \isabound{j}{\isacharparenright}{\kern0pt}{\isacharparenright}{\kern0pt}\ \isabound{X}{\isacharparenright}{\kern0pt}\ {\isacharparenleft}{\kern0pt}\isavar{stT}\ {\isacharparenleft}{\kern0pt}{\isasymlambda}\isabound{j}{\isachardot}{\kern0pt}\ \isavar{sVr}\ {\isacharparenleft}{\kern0pt}\isaconst{Suc}\ \isabound{j}{\isacharparenright}{\kern0pt}{\isacharparenright}{\kern0pt}\ \isabound{X{\isacharprime}{\kern0pt}}{\isacharparenright}{\kern0pt}{\isacharparenright}{\kern0pt}\ {\isasymand}\ {\isacharparenleft}{\kern0pt}{\isasymforall}\isabound{{\isasymDelta}}\ \isabound{x}\ \isabound{X}\ \isabound{Y}{\isachardot}{\kern0pt}\ \isavar{sE}\ \isabound{{\isasymDelta}}\ \isabound{x}\ \isabound{X}\ {\isasymlongrightarrow}\ \isavar{sT}\ \isabound{{\isasymDelta}}\ \isabound{Y}\ {\isasymlongrightarrow}\ \isavar{sE}\ {\isacharparenleft}{\kern0pt}\isavar{sExt}\ \isabound{Y}\ \isabound{{\isasymDelta}}{\isacharparenright}{\kern0pt}\ {\isacharparenleft}{\kern0pt}\isavar{stO}\ {\isacharparenleft}{\kern0pt}{\isasymlambda}\isabound{j}{\isachardot}{\kern0pt}\ \isavar{sVr}\ {\isacharparenleft}{\kern0pt}\isaconst{Suc}\ \isabound{j}{\isacharparenright}{\kern0pt}{\isacharparenright}{\kern0pt}\ \isabound{x}{\isacharparenright}{\kern0pt}\ {\isacharparenleft}{\kern0pt}\isavar{stT}\ {\isacharparenleft}{\kern0pt}{\isasymlambda}\isabound{j}{\isachardot}{\kern0pt}\ \isavar{sVr}\ {\isacharparenleft}{\kern0pt}\isaconst{Suc}\ \isabound{j}{\isacharparenright}{\kern0pt}{\isacharparenright}{\kern0pt}\ \isabound{X}{\isacharparenright}{\kern0pt}{\isacharparenright}{\kern0pt}{\isacharparenright}{\kern0pt}\ {\isasymand}\ {\isacharparenleft}{\kern0pt}{\isacharparenleft}{\kern0pt}{\isacharparenleft}{\kern0pt}{\isasymforall}\isabound{{\isasymDelta}}\ \isabound{x}\ \isabound{y}\ \isabound{X}\ \isabound{Y}{\isachardot}{\kern0pt}\ \isavar{sEE}\ \isabound{{\isasymDelta}}\ \isabound{x}\ \isabound{y}\ \isabound{X}\ {\isasymlongrightarrow}\ \isavar{sT}\ \isabound{{\isasymDelta}}\ \isabound{Y}\ {\isasymlongrightarrow}\ \isavar{sEE}\ {\isacharparenleft}{\kern0pt}\isavar{sExt}\ \isabound{Y}\ \isabound{{\isasymDelta}}{\isacharparenright}{\kern0pt}\ {\isacharparenleft}{\kern0pt}\isavar{stO}\ {\isacharparenleft}{\kern0pt}{\isasymlambda}\isabound{j}{\isachardot}{\kern0pt}\ \isavar{sVr}\ {\isacharparenleft}{\kern0pt}\isaconst{Suc}\ \isabound{j}{\isacharparenright}{\kern0pt}{\isacharparenright}{\kern0pt}\ \isabound{x}{\isacharparenright}{\kern0pt}\ {\isacharparenleft}{\kern0pt}\isavar{stO}\ {\isacharparenleft}{\kern0pt}{\isasymlambda}\isabound{j}{\isachardot}{\kern0pt}\ \isavar{sVr}\ {\isacharparenleft}{\kern0pt}\isaconst{Suc}\ \isabound{j}{\isacharparenright}{\kern0pt}{\isacharparenright}{\kern0pt}\ \isabound{y}{\isacharparenright}{\kern0pt}\ {\isacharparenleft}{\kern0pt}\isavar{stT}\ {\isacharparenleft}{\kern0pt}{\isasymlambda}\isabound{j}{\isachardot}{\kern0pt}\ \isavar{sVr}\ {\isacharparenleft}{\kern0pt}\isaconst{Suc}\ \isabound{j}{\isacharparenright}{\kern0pt}{\isacharparenright}{\kern0pt}\ \isabound{X}{\isacharparenright}{\kern0pt}{\isacharparenright}{\kern0pt}\ {\isasymand}\ {\isacharparenleft}{\kern0pt}{\isasymforall}\isabound{{\isasymDelta}}\ \isabound{X}{\isachardot}{\kern0pt}\ \isavar{sT}\ \isabound{{\isasymDelta}}\ \isabound{X}\ {\isasymlongrightarrow}\ \isavar{sTE}\ \isabound{{\isasymDelta}}\ \isabound{X}\ \isabound{X}{\isacharparenright}{\kern0pt}{\isacharparenright}{\kern0pt}\ {\isasymand}\ {\isacharparenleft}{\kern0pt}{\isasymforall}\isabound{{\isasymDelta}}\ \isabound{X}\ \isabound{Y}{\isachardot}{\kern0pt}\ \isavar{sTE}\ \isabound{{\isasymDelta}}\ \isabound{X}\ \isabound{Y}\ {\isasymlongrightarrow}\ \isavar{sTE}\ \isabound{{\isasymDelta}}\ \isabound{Y}\ \isabound{X}{\isacharparenright}{\kern0pt}\ {\isasymand}\ {\isacharparenleft}{\kern0pt}{\isasymforall}\isabound{{\isasymDelta}}\ \isabound{X}\ \isabound{Y}\ \isabound{Z}{\isachardot}{\kern0pt}\ \isavar{sTE}\ \isabound{{\isasymDelta}}\ \isabound{X}\ \isabound{Y}\ {\isasymlongrightarrow}\ \isavar{sTE}\ \isabound{{\isasymDelta}}\ \isabound{Y}\ \isabound{Z}\ {\isasymlongrightarrow}\ \isavar{sTE}\ \isabound{{\isasymDelta}}\ \isabound{X}\ \isabound{Z}{\isacharparenright}{\kern0pt}\ {\isasymand}\ {\isacharparenleft}{\kern0pt}{\isasymforall}\isabound{{\isasymDelta}}\ \isabound{x}\ \isabound{X}{\isachardot}{\kern0pt}\ \isavar{sE}\ \isabound{{\isasymDelta}}\ \isabound{x}\ \isabound{X}\ {\isasymlongrightarrow}\ \isavar{sT}\ \isabound{{\isasymDelta}}\ \isabound{X}\ {\isasymlongrightarrow}\ \isavar{sEE}\ \isabound{{\isasymDelta}}\ \isabound{x}\ \isabound{x}\ \isabound{X}{\isacharparenright}{\kern0pt}{\isacharparenright}{\kern0pt}\ {\isasymand}\ {\isacharparenleft}{\kern0pt}{\isacharparenleft}{\kern0pt}{\isasymforall}\isabound{{\isasymDelta}}\ \isabound{x}\ \isabound{y}\ \isabound{X}{\isachardot}{\kern0pt}\ \isavar{sEE}\ \isabound{{\isasymDelta}}\ \isabound{x}\ \isabound{y}\ \isabound{X}\ {\isasymlongrightarrow}\ \isavar{sT}\ \isabound{{\isasymDelta}}\ \isabound{X}\ {\isasymlongrightarrow}\ \isavar{sEE}\ \isabound{{\isasymDelta}}\ \isabound{y}\ \isabound{x}\ \isabound{X}{\isacharparenright}{\kern0pt}\ {\isasymand}\ {\isacharparenleft}{\kern0pt}{\isasymforall}\isabound{{\isasymDelta}}\ \isabound{x}\ \isabound{y}\ \isabound{X}\ \isabound{z}{\isachardot}{\kern0pt}\ \isavar{sEE}\ \isabound{{\isasymDelta}}\ \isabound{x}\ \isabound{y}\ \isabound{X}\ {\isasymlongrightarrow}\ \isavar{sEE}\ \isabound{{\isasymDelta}}\ \isabound{y}\ \isabound{z}\ \isabound{X}\ {\isasymlongrightarrow}\ \isavar{sT}\ \isabound{{\isasymDelta}}\ \isabound{X}\ {\isasymlongrightarrow}\ \isavar{sEE}\ \isabound{{\isasymDelta}}\ \isabound{x}\ \isabound{z}\ \isabound{X}{\isacharparenright}{\kern0pt}\ {\isasymand}\ {\isacharparenleft}{\kern0pt}{\isasymforall}\isabound{{\isasymDelta}}\ \isabound{x}\ \isabound{X}\ \isabound{Y}{\isachardot}{\kern0pt}\ \isavar{sE}\ \isabound{{\isasymDelta}}\ \isabound{x}\ \isabound{X}\ {\isasymlongrightarrow}\ \isavar{sTE}\ \isabound{{\isasymDelta}}\ \isabound{X}\ \isabound{Y}\ {\isasymlongrightarrow}\ \isavar{sT}\ \isabound{{\isasymDelta}}\ \isabound{Y}\ {\isasymlongrightarrow}\ \isavar{sE}\ \isabound{{\isasymDelta}}\ \isabound{x}\ \isabound{Y}{\isacharparenright}{\kern0pt}{\isacharparenright}{\kern0pt}\ {\isasymand}\ {\isacharparenleft}{\kern0pt}{\isasymforall}\isabound{{\isasymDelta}}\ \isabound{x}\ \isabound{y}\ \isabound{X}\ \isabound{Y}{\isachardot}{\kern0pt}\ \isavar{sEE}\ \isabound{{\isasymDelta}}\ \isabound{x}\ \isabound{y}\ \isabound{X}\ {\isasymlongrightarrow}\ \isavar{sTE}\ \isabound{{\isasymDelta}}\ \isabound{X}\ \isabound{Y}\ {\isasymlongrightarrow}\ \isavar{sT}\ \isabound{{\isasymDelta}}\ \isabound{Y}\ {\isasymlongrightarrow}\ \isavar{sEE}\ \isabound{{\isasymDelta}}\ \isabound{x}\ \isabound{y}\ \isabound{Y}{\isacharparenright}{\kern0pt}\ {\isasymand}\ {\isacharparenleft}{\kern0pt}{\isasymforall}\isabound{{\isasymDelta}}\ \isabound{x}\ \isabound{X}\ \isabound{Y}{\isachardot}{\kern0pt}\ \isavar{sE}\ \isabound{{\isasymDelta}}\ \isabound{x}\ \isabound{X}\ {\isasymlongrightarrow}\ \isavar{sT}\ {\isacharparenleft}{\kern0pt}\isavar{sExt}\ \isabound{X}\ \isabound{{\isasymDelta}}{\isacharparenright}{\kern0pt}\ \isabound{Y}\ {\isasymlongrightarrow}\ \isavar{sT}\ \isabound{{\isasymDelta}}\ {\isacharparenleft}{\kern0pt}\isavar{stT}\ {\isacharparenleft}{\kern0pt}\isaconst{case{\isacharunderscore}{\kern0pt}nat}\ \isabound{x}\ \isavar{sVr}{\isacharparenright}{\kern0pt}\ \isabound{Y}{\isacharparenright}{\kern0pt}{\isacharparenright}{\kern0pt}\ {\isasymand}\ {\isacharparenleft}{\kern0pt}{\isasymforall}\isabound{{\isasymDelta}}\ \isabound{x}\ \isabound{x{\isacharprime}{\kern0pt}}\ \isabound{X}\ \isabound{Y}\ \isabound{Y{\isacharprime}{\kern0pt}}{\isachardot}{\kern0pt}\ \isavar{sEE}\ \isabound{{\isasymDelta}}\ \isabound{x}\ \isabound{x{\isacharprime}{\kern0pt}}\ \isabound{X}\ {\isasymlongrightarrow}\ \isavar{sTE}\ {\isacharparenleft}{\kern0pt}\isavar{sExt}\ \isabound{X}\ \isabound{{\isasymDelta}}{\isacharparenright}{\kern0pt}\ \isabound{Y}\ \isabound{Y{\isacharprime}{\kern0pt}}\ {\isasymlongrightarrow}\ \isavar{sTE}\ \isabound{{\isasymDelta}}\ {\isacharparenleft}{\kern0pt}\isavar{stT}\ {\isacharparenleft}{\kern0pt}\isaconst{case{\isacharunderscore}{\kern0pt}nat}\ \isabound{x}\ \isavar{sVr}{\isacharparenright}{\kern0pt}\ \isabound{Y}{\isacharparenright}{\kern0pt}\ {\isacharparenleft}{\kern0pt}\isavar{stT}\ {\isacharparenleft}{\kern0pt}\isaconst{case{\isacharunderscore}{\kern0pt}nat}\ \isabound{x{\isacharprime}{\kern0pt}}\ \isavar{sVr}{\isacharparenright}{\kern0pt}\ \isabound{Y{\isacharprime}{\kern0pt}}{\isacharparenright}{\kern0pt}{\isacharparenright}{\kern0pt}}%
}%
\SNIP{Hybrids-Paper-Statements:thm:gms-xid-def-0}{%
\isakeywordONE{thm}\isamarkupfalse%
\ gms{\isacharunderscore}{\kern0pt}xid{\isacharunderscore}{\kern0pt}def%
\isanewline%
}%
\SNIP{Hybrids-Paper-Statements:thm:gms-xid-def-1}{%
\isa{\isaconst{gms{\isacharunderscore}{\kern0pt}xid}\ \isavar{sC}\ \isavar{sT}\ \isavar{sTE}\ \isavar{sE}\ \isavar{sEE}\ \isavar{sExt}\ \isavar{sEmp}\ \isavar{stT}\ \isavar{stO}\ \isavar{sVr}\ \isavar{jsT}\ \isavar{jsO}\ \isavar{jV}\ \isavar{jlT}\ \isavar{jlO}\ \isavar{jiT}\ \isavar{jiO}\ \isavar{ji{\isadigit{2}}O}\ \isavar{eT}\ \isavar{eO}\ \isavar{jId}\ \isavar{jRefl}\ \isavar{tId}\ \isavar{tRefl}\ {\isasymequiv}\ \isaconst{gms{\isacharunderscore}{\kern0pt}psig}\ \isavar{sC}\ \isavar{sT}\ \isavar{sTE}\ \isavar{sE}\ \isavar{sEE}\ \isavar{sExt}\ \isavar{sEmp}\ \isavar{stT}\ \isavar{stO}\ \isavar{sVr}\ \isavar{jsT}\ \isavar{jsO}\ \isavar{jV}\ \isavar{jlT}\ \isavar{jlO}\ \isavar{jiT}\ \isavar{jiO}\ \isavar{ji{\isadigit{2}}O}\ \isavar{eT}\ \isavar{eO}\ {\isasymand}\ \isaconst{gms{\isacharunderscore}{\kern0pt}xid{\isacharunderscore}{\kern0pt}axioms}\ \isavar{sT}\ \isavar{sTE}\ \isavar{sE}\ \isavar{sEE}\ \isavar{stT}\ \isavar{stO}\ \isavar{eT}\ \isavar{eO}\ \isavar{jId}\ \isavar{jRefl}\ \isavar{tId}\ \isavar{tRefl}}%
}%
\SNIP{Hybrids-Paper-Statements:thm:gms-xid-axioms-def-0}{%
\isakeywordONE{thm}\isamarkupfalse%
\ gms{\isacharunderscore}{\kern0pt}xid{\isacharunderscore}{\kern0pt}axioms{\isacharunderscore}{\kern0pt}def%
\isanewline%
}%
\SNIP{Hybrids-Paper-Statements:thm:gms-xid-axioms-def-1}{%
\isa{\isaconst{gms{\isacharunderscore}{\kern0pt}xid{\isacharunderscore}{\kern0pt}axioms}\ \isavar{sT}\ \isavar{sTE}\ \isavar{sE}\ \isavar{sEE}\ \isavar{stT}\ \isavar{stO}\ \isavar{eT}\ \isavar{eO}\ \isavar{jId}\ \isavar{jRefl}\ \isavar{tId}\ \isavar{tRefl}\ {\isasymequiv}\ {\isacharparenleft}{\kern0pt}{\isacharparenleft}{\kern0pt}{\isacharparenleft}{\kern0pt}{\isasymforall}\isabound{A}\ \isabound{a{\isadigit{1}}}\ \isabound{a{\isadigit{2}}}{\isachardot}{\kern0pt}\ \isavar{eT}\ {\isacharparenleft}{\kern0pt}\isavar{jId}\ \isabound{A}\ \isabound{a{\isadigit{1}}}\ \isabound{a{\isadigit{2}}}{\isacharparenright}{\kern0pt}\ {\isacharequal}{\kern0pt}\ \isavar{tId}\ {\isacharparenleft}{\kern0pt}\isavar{eT}\ \isabound{A}{\isacharparenright}{\kern0pt}\ {\isacharparenleft}{\kern0pt}\isavar{eO}\ \isabound{a{\isadigit{1}}}{\isacharparenright}{\kern0pt}\ {\isacharparenleft}{\kern0pt}\isavar{eO}\ \isabound{a{\isadigit{2}}}{\isacharparenright}{\kern0pt}{\isacharparenright}{\kern0pt}\ {\isasymand}\ \isavar{eO}\ \isavar{jRefl}\ {\isacharequal}{\kern0pt}\ \isavar{tRefl}{\isacharparenright}{\kern0pt}\ {\isasymand}\ {\isacharparenleft}{\kern0pt}{\isasymforall}\isabound{{\isasymtau}}\ \isabound{X}\ \isabound{x}\ \isabound{y}{\isachardot}{\kern0pt}\ \isavar{stT}\ \isabound{{\isasymtau}}\ {\isacharparenleft}{\kern0pt}\isavar{tId}\ \isabound{X}\ \isabound{x}\ \isabound{y}{\isacharparenright}{\kern0pt}\ {\isacharequal}{\kern0pt}\ \isavar{tId}\ {\isacharparenleft}{\kern0pt}\isavar{stT}\ \isabound{{\isasymtau}}\ \isabound{X}{\isacharparenright}{\kern0pt}\ {\isacharparenleft}{\kern0pt}\isavar{stO}\ \isabound{{\isasymtau}}\ \isabound{x}{\isacharparenright}{\kern0pt}\ {\isacharparenleft}{\kern0pt}\isavar{stO}\ \isabound{{\isasymtau}}\ \isabound{y}{\isacharparenright}{\kern0pt}{\isacharparenright}{\kern0pt}\ {\isasymand}\ {\isacharparenleft}{\kern0pt}{\isasymforall}\isabound{{\isasymtau}}{\isachardot}{\kern0pt}\ \isavar{stO}\ \isabound{{\isasymtau}}\ \isavar{tRefl}\ {\isacharequal}{\kern0pt}\ \isavar{tRefl}{\isacharparenright}{\kern0pt}{\isacharparenright}{\kern0pt}\ {\isasymand}\ {\isacharparenleft}{\kern0pt}{\isacharparenleft}{\kern0pt}{\isasymforall}\isabound{{\isasymDelta}}\ \isabound{X}\ \isabound{x}\ \isabound{y}{\isachardot}{\kern0pt}\ \isavar{sT}\ \isabound{{\isasymDelta}}\ \isabound{X}\ {\isasymlongrightarrow}\ \isavar{sE}\ \isabound{{\isasymDelta}}\ \isabound{x}\ \isabound{X}\ {\isasymlongrightarrow}\ \isavar{sE}\ \isabound{{\isasymDelta}}\ \isabound{y}\ \isabound{X}\ {\isasymlongrightarrow}\ \isavar{sT}\ \isabound{{\isasymDelta}}\ {\isacharparenleft}{\kern0pt}\isavar{tId}\ \isabound{X}\ \isabound{x}\ \isabound{y}{\isacharparenright}{\kern0pt}{\isacharparenright}{\kern0pt}\ {\isasymand}\ {\isacharparenleft}{\kern0pt}{\isasymforall}\isabound{{\isasymDelta}}\ \isabound{X}\ \isabound{X{\isacharprime}{\kern0pt}}\ \isabound{x}\ \isabound{x{\isacharprime}{\kern0pt}}\ \isabound{y}\ \isabound{y{\isacharprime}{\kern0pt}}{\isachardot}{\kern0pt}\ \isavar{sTE}\ \isabound{{\isasymDelta}}\ \isabound{X}\ \isabound{X{\isacharprime}{\kern0pt}}\ {\isasymlongrightarrow}\ \isavar{sEE}\ \isabound{{\isasymDelta}}\ \isabound{x}\ \isabound{x{\isacharprime}{\kern0pt}}\ \isabound{X}\ {\isasymlongrightarrow}\ \isavar{sEE}\ \isabound{{\isasymDelta}}\ \isabound{y}\ \isabound{y{\isacharprime}{\kern0pt}}\ \isabound{X}\ {\isasymlongrightarrow}\ \isavar{sTE}\ \isabound{{\isasymDelta}}\ {\isacharparenleft}{\kern0pt}\isavar{tId}\ \isabound{X}\ \isabound{x}\ \isabound{y}{\isacharparenright}{\kern0pt}\ {\isacharparenleft}{\kern0pt}\isavar{tId}\ \isabound{X{\isacharprime}{\kern0pt}}\ \isabound{x{\isacharprime}{\kern0pt}}\ \isabound{y{\isacharprime}{\kern0pt}}{\isacharparenright}{\kern0pt}{\isacharparenright}{\kern0pt}{\isacharparenright}{\kern0pt}\ {\isasymand}\ {\isacharparenleft}{\kern0pt}{\isasymforall}\isabound{{\isasymDelta}}\ \isabound{x}\ \isabound{y}\ \isabound{X}{\isachardot}{\kern0pt}\ \isavar{sEE}\ \isabound{{\isasymDelta}}\ \isabound{x}\ \isabound{y}\ \isabound{X}\ {\isasymlongrightarrow}\ \isavar{sT}\ \isabound{{\isasymDelta}}\ {\isacharparenleft}{\kern0pt}\isavar{tId}\ \isabound{X}\ \isabound{x}\ \isabound{y}{\isacharparenright}{\kern0pt}\ {\isasymlongrightarrow}\ \isavar{sE}\ \isabound{{\isasymDelta}}\ \isavar{tRefl}\ {\isacharparenleft}{\kern0pt}\isavar{tId}\ \isabound{X}\ \isabound{x}\ \isabound{y}{\isacharparenright}{\kern0pt}{\isacharparenright}{\kern0pt}\ {\isasymand}\ {\isacharparenleft}{\kern0pt}{\isasymforall}\isabound{{\isasymDelta}}\ \isabound{w}\ \isabound{X}\ \isabound{x}\ \isabound{y}{\isachardot}{\kern0pt}\ \isavar{sE}\ \isabound{{\isasymDelta}}\ \isabound{w}\ {\isacharparenleft}{\kern0pt}\isavar{tId}\ \isabound{X}\ \isabound{x}\ \isabound{y}{\isacharparenright}{\kern0pt}\ {\isasymlongrightarrow}\ \isavar{sT}\ \isabound{{\isasymDelta}}\ \isabound{X}\ {\isasymlongrightarrow}\ \isavar{sEE}\ \isabound{{\isasymDelta}}\ \isabound{x}\ \isabound{y}\ \isabound{X}{\isacharparenright}{\kern0pt}\ {\isasymand}\ {\isacharparenleft}{\kern0pt}{\isasymforall}\isabound{{\isasymDelta}}\ \isabound{w}\ \isabound{X}\ \isabound{x}\ \isabound{y}{\isachardot}{\kern0pt}\ \isavar{sE}\ \isabound{{\isasymDelta}}\ \isabound{w}\ {\isacharparenleft}{\kern0pt}\isavar{tId}\ \isabound{X}\ \isabound{x}\ \isabound{y}{\isacharparenright}{\kern0pt}\ {\isasymlongrightarrow}\ \isavar{sT}\ \isabound{{\isasymDelta}}\ \isabound{X}\ {\isasymlongrightarrow}\ \isavar{sE}\ \isabound{{\isasymDelta}}\ \isabound{x}\ \isabound{X}\ {\isasymlongrightarrow}\ \isavar{sE}\ \isabound{{\isasymDelta}}\ \isabound{y}\ \isabound{X}\ {\isasymlongrightarrow}\ \isavar{sEE}\ \isabound{{\isasymDelta}}\ \isabound{w}\ \isavar{tRefl}\ {\isacharparenleft}{\kern0pt}\isavar{tId}\ \isabound{X}\ \isabound{x}\ \isabound{y}{\isacharparenright}{\kern0pt}{\isacharparenright}{\kern0pt}}%
}%
\SNIP{Hybrids-Paper-Statements:thm:gcalc-sig-spine-def-0}{%
\isakeywordONE{thm}\isamarkupfalse%
\ gcalc{\isacharunderscore}{\kern0pt}sig{\isacharunderscore}{\kern0pt}spine{\isacharunderscore}{\kern0pt}def%
\isanewline%
}%
\SNIP{Hybrids-Paper-Statements:thm:gcalc-sig-spine-def-1}{%
\isa{\isaconst{gcalc{\isacharunderscore}{\kern0pt}sig{\isacharunderscore}{\kern0pt}spine}\ \isavar{W}\ \isavar{HS}\ \isavar{ent}\ {\isasymequiv}\ \isaconst{gcalc{\isacharunderscore}{\kern0pt}sig{\isacharunderscore}{\kern0pt}beta}\ \isavar{W}\ \isavar{HS}\ \isavar{ent}\ {\isasymand}\ \isaconst{gcalc{\isacharunderscore}{\kern0pt}sig{\isacharunderscore}{\kern0pt}spine{\isacharunderscore}{\kern0pt}axioms}\ \isavar{HS}}%
}%
\SNIP{Hybrids-Paper-Statements:thm:gcalc-sig-spine-axioms-def-0}{%
\isakeywordONE{thm}\isamarkupfalse%
\ gcalc{\isacharunderscore}{\kern0pt}sig{\isacharunderscore}{\kern0pt}spine{\isacharunderscore}{\kern0pt}axioms{\isacharunderscore}{\kern0pt}def%
\isanewline%
}%
\SNIP{Hybrids-Paper-Statements:thm:gcalc-sig-spine-axioms-def-1}{%
\isa{\isaconst{gcalc{\isacharunderscore}{\kern0pt}sig{\isacharunderscore}{\kern0pt}spine{\isacharunderscore}{\kern0pt}axioms}\ \isavar{HS}\ {\isasymequiv}\ {\isasymforall}\isabound{t}\ \isabound{t{\isacharprime}{\kern0pt}}\ \isabound{u}{\isachardot}{\kern0pt}\ \isavar{HS}\ \isabound{t}\ \isabound{t{\isacharprime}{\kern0pt}}\ {\isasymlongrightarrow}\ \isavar{HS}\ {\isacharparenleft}{\kern0pt}\isaconst{rga{\isachardot}{\kern0pt}trmApp}\ \isabound{t}\ \isabound{u}{\isacharparenright}{\kern0pt}\ {\isacharparenleft}{\kern0pt}\isaconst{rga{\isachardot}{\kern0pt}trmApp}\ \isabound{t{\isacharprime}{\kern0pt}}\ \isabound{u}{\isacharparenright}{\kern0pt}}%
}%
\SNIP{Hybrids-Paper-Statements:thm:tc-gzf-def-0}{%
\isakeywordONE{thm}\isamarkupfalse%
\ tc{\isacharunderscore}{\kern0pt}gzf{\isacharunderscore}{\kern0pt}def%
\isanewline%
}%
\SNIP{Hybrids-Paper-Statements:thm:tc-gzf-def-1}{%
\isa{\isaconst{tc{\isacharunderscore}{\kern0pt}gzf}\ \isavar{gp}\ {\isasymequiv}\ \isaconst{PSati}\ {\isasymin}\ \isavar{gp}\ {\isasymand}\ \isaconst{PFound}\ {\isasymin}\ \isavar{gp}}%
}%
\SNIP{Hybrids-Paper-Statements:thm:gml-fsig-def-0}{%
\isakeywordONE{thm}\isamarkupfalse%
\ gml{\isacharunderscore}{\kern0pt}fsig{\isacharunderscore}{\kern0pt}def%
\isanewline%
}%
\SNIP{Hybrids-Paper-Statements:thm:gml-fsig-def-1}{%
\isa{\isaconst{gml{\isacharunderscore}{\kern0pt}fsig}\ \isavar{sS}\ \isavar{sEq}\ \isavar{sMem}\ \isavar{sAll}\ \isavar{W}\ \isavar{HS}\ \isavar{ent}\ \isavar{gPi}\ \isavar{gSig}\ \isavar{gPlus}\ \isavar{gId}\ \isavar{gFin}\ \isavar{gNat}\ \isavar{gLam}\ \isavar{gApp}\ \isavar{gPair}\ \isavar{gSpl}\ \isavar{gInl}\ \isavar{gInr}\ \isavar{gCase}\ \isavar{gRefl}\ \isavar{gFinEl}\ \isavar{gFinRec}\ \isavar{gZero}\ \isavar{gSuc}\ \isavar{gRec}\ {\isasymequiv}\ \isaconst{gsetW}\ \isavar{sS}\ \isavar{sEq}\ \isavar{sMem}\ \isavar{sAll}\ \isavar{W}\ \isavar{HS}\ \isavar{ent}\ {\isasymand}\ \isaconst{gml{\isacharunderscore}{\kern0pt}fsig{\isacharunderscore}{\kern0pt}axioms}\ \isavar{W}\ \isavar{gPi}\ \isavar{gSig}\ \isavar{gPlus}\ \isavar{gId}\ \isavar{gFin}\ \isavar{gNat}\ \isavar{gLam}\ \isavar{gApp}\ \isavar{gPair}\ \isavar{gSpl}\ \isavar{gInl}\ \isavar{gInr}\ \isavar{gCase}\ \isavar{gRefl}\ \isavar{gFinEl}\ \isavar{gFinRec}\ \isavar{gZero}\ \isavar{gSuc}\ \isavar{gRec}}%
}%
\SNIP{Hybrids-Paper-Statements:thm:gml-fsig-axioms-def-0}{%
\isakeywordONE{thm}\isamarkupfalse%
\ gml{\isacharunderscore}{\kern0pt}fsig{\isacharunderscore}{\kern0pt}axioms{\isacharunderscore}{\kern0pt}def%
\isanewline%
}%
\SNIP{Hybrids-Paper-Statements:thm:gml-fsig-axioms-def-1}{%
\isa{\isaconst{gml{\isacharunderscore}{\kern0pt}fsig{\isacharunderscore}{\kern0pt}axioms}\ \isavar{W}\ \isavar{gPi}\ \isavar{gSig}\ \isavar{gPlus}\ \isavar{gId}\ \isavar{gFin}\ \isavar{gNat}\ \isavar{gLam}\ \isavar{gApp}\ \isavar{gPair}\ \isavar{gSpl}\ \isavar{gInl}\ \isavar{gInr}\ \isavar{gCase}\ \isavar{gRefl}\ \isavar{gFinEl}\ \isavar{gFinRec}\ \isavar{gZero}\ \isavar{gSuc}\ \isavar{gRec}\ {\isasymequiv}\ {\isacharparenleft}{\kern0pt}{\isacharparenleft}{\kern0pt}{\isacharparenleft}{\kern0pt}{\isacharparenleft}{\kern0pt}{\isacharparenleft}{\kern0pt}{\isasymforall}\isabound{{\isasymsigma}}\ \isabound{a}\ \isabound{b}{\isachardot}{\kern0pt}\ \isabound{{\isasymsigma}}\ {\isasymdownharpoonleft}\ \isavar{gPi}\ \isabound{a}\ \isabound{b}\ {\isacharequal}{\kern0pt}\ \isavar{gPi}\ {\isacharparenleft}{\kern0pt}\isabound{{\isasymsigma}}\ {\isasymdownharpoonleft}\ \isabound{a}{\isacharparenright}{\kern0pt}\ {\isacharparenleft}{\kern0pt}\isaconst{subf{\isacharunderscore}{\kern0pt}lift}\ {\isadigit{0}}\ {\isacharparenleft}{\kern0pt}\isaconst{Suc}\ {\isadigit{0}}{\isacharparenright}{\kern0pt}\ \isabound{{\isasymsigma}}\ {\isasymdownharpoonleft}\ \isabound{b}{\isacharparenright}{\kern0pt}{\isacharparenright}{\kern0pt}\ {\isasymand}\ {\isacharparenleft}{\kern0pt}{\isasymforall}\isabound{{\isasymsigma}}\ \isabound{a}\ \isabound{b}{\isachardot}{\kern0pt}\ \isabound{{\isasymsigma}}\ {\isasymdownharpoonleft}\ \isavar{gSig}\ \isabound{a}\ \isabound{b}\ {\isacharequal}{\kern0pt}\ \isavar{gSig}\ {\isacharparenleft}{\kern0pt}\isabound{{\isasymsigma}}\ {\isasymdownharpoonleft}\ \isabound{a}{\isacharparenright}{\kern0pt}\ {\isacharparenleft}{\kern0pt}\isaconst{subf{\isacharunderscore}{\kern0pt}lift}\ {\isadigit{0}}\ {\isacharparenleft}{\kern0pt}\isaconst{Suc}\ {\isadigit{0}}{\isacharparenright}{\kern0pt}\ \isabound{{\isasymsigma}}\ {\isasymdownharpoonleft}\ \isabound{b}{\isacharparenright}{\kern0pt}{\isacharparenright}{\kern0pt}{\isacharparenright}{\kern0pt}\ {\isasymand}\ {\isacharparenleft}{\kern0pt}{\isasymforall}\isabound{{\isasymsigma}}\ \isabound{a}\ \isabound{b}{\isachardot}{\kern0pt}\ \isabound{{\isasymsigma}}\ {\isasymdownharpoonleft}\ \isavar{gPlus}\ \isabound{a}\ \isabound{b}\ {\isacharequal}{\kern0pt}\ \isavar{gPlus}\ {\isacharparenleft}{\kern0pt}\isabound{{\isasymsigma}}\ {\isasymdownharpoonleft}\ \isabound{a}{\isacharparenright}{\kern0pt}\ {\isacharparenleft}{\kern0pt}\isabound{{\isasymsigma}}\ {\isasymdownharpoonleft}\ \isabound{b}{\isacharparenright}{\kern0pt}{\isacharparenright}{\kern0pt}\ {\isasymand}\ {\isacharparenleft}{\kern0pt}{\isasymforall}\isabound{{\isasymsigma}}\ \isabound{a}\ \isabound{x}\ \isabound{y}{\isachardot}{\kern0pt}\ \isabound{{\isasymsigma}}\ {\isasymdownharpoonleft}\ \isavar{gId}\ \isabound{a}\ \isabound{x}\ \isabound{y}\ {\isacharequal}{\kern0pt}\ \isavar{gId}\ {\isacharparenleft}{\kern0pt}\isabound{{\isasymsigma}}\ {\isasymdownharpoonleft}\ \isabound{a}{\isacharparenright}{\kern0pt}\ {\isacharparenleft}{\kern0pt}\isabound{{\isasymsigma}}\ {\isasymdownharpoonleft}\ \isabound{x}{\isacharparenright}{\kern0pt}\ {\isacharparenleft}{\kern0pt}\isabound{{\isasymsigma}}\ {\isasymdownharpoonleft}\ \isabound{y}{\isacharparenright}{\kern0pt}{\isacharparenright}{\kern0pt}{\isacharparenright}{\kern0pt}\ {\isasymand}\ {\isacharparenleft}{\kern0pt}{\isacharparenleft}{\kern0pt}{\isasymforall}\isabound{{\isasymsigma}}\ \isabound{k}{\isachardot}{\kern0pt}\ \isabound{{\isasymsigma}}\ {\isasymdownharpoonleft}\ \isavar{gFin}\ \isabound{k}\ {\isacharequal}{\kern0pt}\ \isavar{gFin}\ \isabound{k}{\isacharparenright}{\kern0pt}\ {\isasymand}\ {\isacharparenleft}{\kern0pt}{\isasymforall}\isabound{{\isasymsigma}}{\isachardot}{\kern0pt}\ \isabound{{\isasymsigma}}\ {\isasymdownharpoonleft}\ \isavar{gNat}\ {\isacharequal}{\kern0pt}\ \isavar{gNat}{\isacharparenright}{\kern0pt}{\isacharparenright}{\kern0pt}\ {\isasymand}\ {\isacharparenleft}{\kern0pt}{\isasymforall}\isabound{{\isasymsigma}}\ \isabound{a}\ \isabound{t}{\isachardot}{\kern0pt}\ \isabound{{\isasymsigma}}\ {\isasymdownharpoonleft}\ \isavar{gLam}\ \isabound{a}\ \isabound{t}\ {\isacharequal}{\kern0pt}\ \isavar{gLam}\ {\isacharparenleft}{\kern0pt}\isabound{{\isasymsigma}}\ {\isasymdownharpoonleft}\ \isabound{a}{\isacharparenright}{\kern0pt}\ {\isacharparenleft}{\kern0pt}\isaconst{subf{\isacharunderscore}{\kern0pt}lift}\ {\isadigit{0}}\ {\isacharparenleft}{\kern0pt}\isaconst{Suc}\ {\isadigit{0}}{\isacharparenright}{\kern0pt}\ \isabound{{\isasymsigma}}\ {\isasymdownharpoonleft}\ \isabound{t}{\isacharparenright}{\kern0pt}{\isacharparenright}{\kern0pt}\ {\isasymand}\ {\isacharparenleft}{\kern0pt}{\isasymforall}\isabound{{\isasymsigma}}\ \isabound{f}\ \isabound{x}{\isachardot}{\kern0pt}\ \isabound{{\isasymsigma}}\ {\isasymdownharpoonleft}\ \isavar{gApp}\ \isabound{f}\ \isabound{x}\ {\isacharequal}{\kern0pt}\ \isavar{gApp}\ {\isacharparenleft}{\kern0pt}\isabound{{\isasymsigma}}\ {\isasymdownharpoonleft}\ \isabound{f}{\isacharparenright}{\kern0pt}\ {\isacharparenleft}{\kern0pt}\isabound{{\isasymsigma}}\ {\isasymdownharpoonleft}\ \isabound{x}{\isacharparenright}{\kern0pt}{\isacharparenright}{\kern0pt}\ {\isasymand}\ {\isacharparenleft}{\kern0pt}{\isasymforall}\isabound{{\isasymsigma}}\ \isabound{x}\ \isabound{y}{\isachardot}{\kern0pt}\ \isabound{{\isasymsigma}}\ {\isasymdownharpoonleft}\ \isavar{gPair}\ \isabound{x}\ \isabound{y}\ {\isacharequal}{\kern0pt}\ \isavar{gPair}\ {\isacharparenleft}{\kern0pt}\isabound{{\isasymsigma}}\ {\isasymdownharpoonleft}\ \isabound{x}{\isacharparenright}{\kern0pt}\ {\isacharparenleft}{\kern0pt}\isabound{{\isasymsigma}}\ {\isasymdownharpoonleft}\ \isabound{y}{\isacharparenright}{\kern0pt}{\isacharparenright}{\kern0pt}{\isacharparenright}{\kern0pt}\ {\isasymand}\ {\isacharparenleft}{\kern0pt}{\isacharparenleft}{\kern0pt}{\isacharparenleft}{\kern0pt}{\isasymforall}\isabound{{\isasymsigma}}\ \isabound{C}\ \isabound{d}\ \isabound{c}{\isachardot}{\kern0pt}\ \isabound{{\isasymsigma}}\ {\isasymdownharpoonleft}\ \isavar{gSpl}\ \isabound{C}\ \isabound{d}\ \isabound{c}\ {\isacharequal}{\kern0pt}\ \isavar{gSpl}\ {\isacharparenleft}{\kern0pt}\isaconst{subf{\isacharunderscore}{\kern0pt}lift}\ {\isadigit{0}}\ {\isacharparenleft}{\kern0pt}\isaconst{Suc}\ {\isadigit{0}}{\isacharparenright}{\kern0pt}\ \isabound{{\isasymsigma}}\ {\isasymdownharpoonleft}\ \isabound{C}{\isacharparenright}{\kern0pt}\ {\isacharparenleft}{\kern0pt}\isaconst{subf{\isacharunderscore}{\kern0pt}lift}\ {\isadigit{0}}\ {\isacharparenleft}{\kern0pt}\isaconst{Suc}\ {\isacharparenleft}{\kern0pt}\isaconst{Suc}\ {\isadigit{0}}{\isacharparenright}{\kern0pt}{\isacharparenright}{\kern0pt}\ \isabound{{\isasymsigma}}\ {\isasymdownharpoonleft}\ \isabound{d}{\isacharparenright}{\kern0pt}\ {\isacharparenleft}{\kern0pt}\isabound{{\isasymsigma}}\ {\isasymdownharpoonleft}\ \isabound{c}{\isacharparenright}{\kern0pt}{\isacharparenright}{\kern0pt}\ {\isasymand}\ {\isacharparenleft}{\kern0pt}{\isasymforall}\isabound{{\isasymsigma}}\ \isabound{x}{\isachardot}{\kern0pt}\ \isabound{{\isasymsigma}}\ {\isasymdownharpoonleft}\ \isavar{gInl}\ \isabound{x}\ {\isacharequal}{\kern0pt}\ \isavar{gInl}\ {\isacharparenleft}{\kern0pt}\isabound{{\isasymsigma}}\ {\isasymdownharpoonleft}\ \isabound{x}{\isacharparenright}{\kern0pt}{\isacharparenright}{\kern0pt}{\isacharparenright}{\kern0pt}\ {\isasymand}\ {\isacharparenleft}{\kern0pt}{\isasymforall}\isabound{{\isasymsigma}}\ \isabound{x}{\isachardot}{\kern0pt}\ \isabound{{\isasymsigma}}\ {\isasymdownharpoonleft}\ \isavar{gInr}\ \isabound{x}\ {\isacharequal}{\kern0pt}\ \isavar{gInr}\ {\isacharparenleft}{\kern0pt}\isabound{{\isasymsigma}}\ {\isasymdownharpoonleft}\ \isabound{x}{\isacharparenright}{\kern0pt}{\isacharparenright}{\kern0pt}\ {\isasymand}\ {\isacharparenleft}{\kern0pt}{\isasymforall}\isabound{{\isasymsigma}}\ \isabound{C}\ \isabound{d}\ \isabound{e}\ \isabound{c}{\isachardot}{\kern0pt}\ \isabound{{\isasymsigma}}\ {\isasymdownharpoonleft}\ \isavar{gCase}\ \isabound{C}\ \isabound{d}\ \isabound{e}\ \isabound{c}\ {\isacharequal}{\kern0pt}\ \isavar{gCase}\ {\isacharparenleft}{\kern0pt}\isaconst{subf{\isacharunderscore}{\kern0pt}lift}\ {\isadigit{0}}\ {\isacharparenleft}{\kern0pt}\isaconst{Suc}\ {\isadigit{0}}{\isacharparenright}{\kern0pt}\ \isabound{{\isasymsigma}}\ {\isasymdownharpoonleft}\ \isabound{C}{\isacharparenright}{\kern0pt}\ {\isacharparenleft}{\kern0pt}\isaconst{subf{\isacharunderscore}{\kern0pt}lift}\ {\isadigit{0}}\ {\isacharparenleft}{\kern0pt}\isaconst{Suc}\ {\isadigit{0}}{\isacharparenright}{\kern0pt}\ \isabound{{\isasymsigma}}\ {\isasymdownharpoonleft}\ \isabound{d}{\isacharparenright}{\kern0pt}\ {\isacharparenleft}{\kern0pt}\isaconst{subf{\isacharunderscore}{\kern0pt}lift}\ {\isadigit{0}}\ {\isacharparenleft}{\kern0pt}\isaconst{Suc}\ {\isadigit{0}}{\isacharparenright}{\kern0pt}\ \isabound{{\isasymsigma}}\ {\isasymdownharpoonleft}\ \isabound{e}{\isacharparenright}{\kern0pt}\ {\isacharparenleft}{\kern0pt}\isabound{{\isasymsigma}}\ {\isasymdownharpoonleft}\ \isabound{c}{\isacharparenright}{\kern0pt}{\isacharparenright}{\kern0pt}\ {\isasymand}\ {\isacharparenleft}{\kern0pt}{\isasymforall}\isabound{{\isasymsigma}}{\isachardot}{\kern0pt}\ \isabound{{\isasymsigma}}\ {\isasymdownharpoonleft}\ \isavar{gRefl}\ {\isacharequal}{\kern0pt}\ \isavar{gRefl}{\isacharparenright}{\kern0pt}{\isacharparenright}{\kern0pt}\ {\isasymand}\ {\isacharparenleft}{\kern0pt}{\isacharparenleft}{\kern0pt}{\isasymforall}\isabound{{\isasymsigma}}\ \isabound{k}\ \isabound{m}{\isachardot}{\kern0pt}\ \isabound{{\isasymsigma}}\ {\isasymdownharpoonleft}\ \isavar{gFinEl}\ \isabound{k}\ \isabound{m}\ {\isacharequal}{\kern0pt}\ \isavar{gFinEl}\ \isabound{k}\ \isabound{m}{\isacharparenright}{\kern0pt}\ {\isasymand}\ {\isacharparenleft}{\kern0pt}{\isasymforall}\isabound{{\isasymsigma}}\ \isabound{k}\ \isabound{C}\ \isabound{cs}\ \isabound{c}{\isachardot}{\kern0pt}\ \isabound{{\isasymsigma}}\ {\isasymdownharpoonleft}\ \isavar{gFinRec}\ \isabound{k}\ \isabound{C}\ \isabound{cs}\ \isabound{c}\ {\isacharequal}{\kern0pt}\ \isavar{gFinRec}\ \isabound{k}\ {\isacharparenleft}{\kern0pt}\isaconst{subf{\isacharunderscore}{\kern0pt}lift}\ {\isadigit{0}}\ {\isacharparenleft}{\kern0pt}\isaconst{Suc}\ {\isadigit{0}}{\isacharparenright}{\kern0pt}\ \isabound{{\isasymsigma}}\ {\isasymdownharpoonleft}\ \isabound{C}{\isacharparenright}{\kern0pt}\ {\isacharparenleft}{\kern0pt}\isaconst{map}\ {\isacharparenleft}{\kern0pt}{\isacharparenleft}{\kern0pt}{\isasymdownharpoonleft}{\isacharparenright}{\kern0pt}\ \isabound{{\isasymsigma}}{\isacharparenright}{\kern0pt}\ \isabound{cs}{\isacharparenright}{\kern0pt}\ {\isacharparenleft}{\kern0pt}\isabound{{\isasymsigma}}\ {\isasymdownharpoonleft}\ \isabound{c}{\isacharparenright}{\kern0pt}{\isacharparenright}{\kern0pt}{\isacharparenright}{\kern0pt}\ {\isasymand}\ {\isacharparenleft}{\kern0pt}{\isasymforall}\isabound{{\isasymsigma}}{\isachardot}{\kern0pt}\ \isabound{{\isasymsigma}}\ {\isasymdownharpoonleft}\ \isavar{gZero}\ {\isacharequal}{\kern0pt}\ \isavar{gZero}{\isacharparenright}{\kern0pt}\ {\isasymand}\ {\isacharparenleft}{\kern0pt}{\isasymforall}\isabound{{\isasymsigma}}\ \isabound{x}{\isachardot}{\kern0pt}\ \isabound{{\isasymsigma}}\ {\isasymdownharpoonleft}\ \isavar{gSuc}\ \isabound{x}\ {\isacharequal}{\kern0pt}\ \isavar{gSuc}\ {\isacharparenleft}{\kern0pt}\isabound{{\isasymsigma}}\ {\isasymdownharpoonleft}\ \isabound{x}{\isacharparenright}{\kern0pt}{\isacharparenright}{\kern0pt}\ {\isasymand}\ {\isacharparenleft}{\kern0pt}{\isasymforall}\isabound{{\isasymsigma}}\ \isabound{C}\ \isabound{z}\ \isabound{s}\ \isabound{n}{\isachardot}{\kern0pt}\ \isabound{{\isasymsigma}}\ {\isasymdownharpoonleft}\ \isavar{gRec}\ \isabound{C}\ \isabound{z}\ \isabound{s}\ \isabound{n}\ {\isacharequal}{\kern0pt}\ \isavar{gRec}\ {\isacharparenleft}{\kern0pt}\isaconst{subf{\isacharunderscore}{\kern0pt}lift}\ {\isadigit{0}}\ {\isacharparenleft}{\kern0pt}\isaconst{Suc}\ {\isadigit{0}}{\isacharparenright}{\kern0pt}\ \isabound{{\isasymsigma}}\ {\isasymdownharpoonleft}\ \isabound{C}{\isacharparenright}{\kern0pt}\ {\isacharparenleft}{\kern0pt}\isabound{{\isasymsigma}}\ {\isasymdownharpoonleft}\ \isabound{z}{\isacharparenright}{\kern0pt}\ {\isacharparenleft}{\kern0pt}\isaconst{subf{\isacharunderscore}{\kern0pt}lift}\ {\isadigit{0}}\ {\isacharparenleft}{\kern0pt}\isaconst{Suc}\ {\isacharparenleft}{\kern0pt}\isaconst{Suc}\ {\isadigit{0}}{\isacharparenright}{\kern0pt}{\isacharparenright}{\kern0pt}\ \isabound{{\isasymsigma}}\ {\isasymdownharpoonleft}\ \isabound{s}{\isacharparenright}{\kern0pt}\ {\isacharparenleft}{\kern0pt}\isabound{{\isasymsigma}}\ {\isasymdownharpoonleft}\ \isabound{n}{\isacharparenright}{\kern0pt}{\isacharparenright}{\kern0pt}{\isacharparenright}{\kern0pt}\ {\isasymand}\ {\isacharparenleft}{\kern0pt}{\isacharparenleft}{\kern0pt}{\isacharparenleft}{\kern0pt}{\isacharparenleft}{\kern0pt}{\isasymforall}\isabound{a}\ \isabound{b}{\isachardot}{\kern0pt}\ \isavar{W}\ \isabound{a}\ {\isasymlongrightarrow}\ \isavar{W}\ \isabound{b}\ {\isasymlongrightarrow}\ \isavar{W}\ {\isacharparenleft}{\kern0pt}\isavar{gPi}\ \isabound{a}\ \isabound{b}{\isacharparenright}{\kern0pt}{\isacharparenright}{\kern0pt}\ {\isasymand}\ {\isacharparenleft}{\kern0pt}{\isasymforall}\isabound{a}\ \isabound{b}{\isachardot}{\kern0pt}\ \isavar{W}\ \isabound{a}\ {\isasymlongrightarrow}\ \isavar{W}\ \isabound{b}\ {\isasymlongrightarrow}\ \isavar{W}\ {\isacharparenleft}{\kern0pt}\isavar{gSig}\ \isabound{a}\ \isabound{b}{\isacharparenright}{\kern0pt}{\isacharparenright}{\kern0pt}{\isacharparenright}{\kern0pt}\ {\isasymand}\ {\isacharparenleft}{\kern0pt}{\isasymforall}\isabound{a}\ \isabound{b}{\isachardot}{\kern0pt}\ \isavar{W}\ \isabound{a}\ {\isasymlongrightarrow}\ \isavar{W}\ \isabound{b}\ {\isasymlongrightarrow}\ \isavar{W}\ {\isacharparenleft}{\kern0pt}\isavar{gPlus}\ \isabound{a}\ \isabound{b}{\isacharparenright}{\kern0pt}{\isacharparenright}{\kern0pt}\ {\isasymand}\ {\isacharparenleft}{\kern0pt}{\isasymforall}\isabound{a}\ \isabound{x}\ \isabound{y}{\isachardot}{\kern0pt}\ \isavar{W}\ \isabound{a}\ {\isasymlongrightarrow}\ \isavar{W}\ \isabound{x}\ {\isasymlongrightarrow}\ \isavar{W}\ \isabound{y}\ {\isasymlongrightarrow}\ \isavar{W}\ {\isacharparenleft}{\kern0pt}\isavar{gId}\ \isabound{a}\ \isabound{x}\ \isabound{y}{\isacharparenright}{\kern0pt}{\isacharparenright}{\kern0pt}{\isacharparenright}{\kern0pt}\ {\isasymand}\ {\isacharparenleft}{\kern0pt}{\isacharparenleft}{\kern0pt}{\isasymforall}\isabound{k}{\isachardot}{\kern0pt}\ \isavar{W}\ {\isacharparenleft}{\kern0pt}\isavar{gFin}\ \isabound{k}{\isacharparenright}{\kern0pt}{\isacharparenright}{\kern0pt}\ {\isasymand}\ \isavar{W}\ \isavar{gNat}{\isacharparenright}{\kern0pt}\ {\isasymand}\ {\isacharparenleft}{\kern0pt}{\isasymforall}\isabound{a}\ \isabound{t}{\isachardot}{\kern0pt}\ \isavar{W}\ \isabound{a}\ {\isasymlongrightarrow}\ \isavar{W}\ \isabound{t}\ {\isasymlongrightarrow}\ \isavar{W}\ {\isacharparenleft}{\kern0pt}\isavar{gLam}\ \isabound{a}\ \isabound{t}{\isacharparenright}{\kern0pt}{\isacharparenright}{\kern0pt}\ {\isasymand}\ {\isacharparenleft}{\kern0pt}{\isasymforall}\isabound{f}\ \isabound{x}{\isachardot}{\kern0pt}\ \isavar{W}\ \isabound{f}\ {\isasymlongrightarrow}\ \isavar{W}\ \isabound{x}\ {\isasymlongrightarrow}\ \isavar{W}\ {\isacharparenleft}{\kern0pt}\isavar{gApp}\ \isabound{f}\ \isabound{x}{\isacharparenright}{\kern0pt}{\isacharparenright}{\kern0pt}\ {\isasymand}\ {\isacharparenleft}{\kern0pt}{\isasymforall}\isabound{x}\ \isabound{y}{\isachardot}{\kern0pt}\ \isavar{W}\ \isabound{x}\ {\isasymlongrightarrow}\ \isavar{W}\ \isabound{y}\ {\isasymlongrightarrow}\ \isavar{W}\ {\isacharparenleft}{\kern0pt}\isavar{gPair}\ \isabound{x}\ \isabound{y}{\isacharparenright}{\kern0pt}{\isacharparenright}{\kern0pt}{\isacharparenright}{\kern0pt}\ {\isasymand}\ {\isacharparenleft}{\kern0pt}{\isacharparenleft}{\kern0pt}{\isacharparenleft}{\kern0pt}{\isasymforall}\isabound{C}\ \isabound{d}\ \isabound{c}{\isachardot}{\kern0pt}\ \isavar{W}\ \isabound{C}\ {\isasymlongrightarrow}\ \isavar{W}\ \isabound{d}\ {\isasymlongrightarrow}\ \isavar{W}\ \isabound{c}\ {\isasymlongrightarrow}\ \isavar{W}\ {\isacharparenleft}{\kern0pt}\isavar{gSpl}\ \isabound{C}\ \isabound{d}\ \isabound{c}{\isacharparenright}{\kern0pt}{\isacharparenright}{\kern0pt}\ {\isasymand}\ {\isacharparenleft}{\kern0pt}{\isasymforall}\isabound{x}{\isachardot}{\kern0pt}\ \isavar{W}\ \isabound{x}\ {\isasymlongrightarrow}\ \isavar{W}\ {\isacharparenleft}{\kern0pt}\isavar{gInl}\ \isabound{x}{\isacharparenright}{\kern0pt}{\isacharparenright}{\kern0pt}{\isacharparenright}{\kern0pt}\ {\isasymand}\ {\isacharparenleft}{\kern0pt}{\isasymforall}\isabound{x}{\isachardot}{\kern0pt}\ \isavar{W}\ \isabound{x}\ {\isasymlongrightarrow}\ \isavar{W}\ {\isacharparenleft}{\kern0pt}\isavar{gInr}\ \isabound{x}{\isacharparenright}{\kern0pt}{\isacharparenright}{\kern0pt}\ {\isasymand}\ {\isacharparenleft}{\kern0pt}{\isasymforall}\isabound{C}\ \isabound{d}\ \isabound{e}\ \isabound{c}{\isachardot}{\kern0pt}\ \isavar{W}\ \isabound{C}\ {\isasymlongrightarrow}\ \isavar{W}\ \isabound{d}\ {\isasymlongrightarrow}\ \isavar{W}\ \isabound{e}\ {\isasymlongrightarrow}\ \isavar{W}\ \isabound{c}\ {\isasymlongrightarrow}\ \isavar{W}\ {\isacharparenleft}{\kern0pt}\isavar{gCase}\ \isabound{C}\ \isabound{d}\ \isabound{e}\ \isabound{c}{\isacharparenright}{\kern0pt}{\isacharparenright}{\kern0pt}\ {\isasymand}\ \isavar{W}\ \isavar{gRefl}{\isacharparenright}{\kern0pt}\ {\isasymand}\ {\isacharparenleft}{\kern0pt}{\isacharparenleft}{\kern0pt}{\isasymforall}\isabound{k}\ \isabound{m}{\isachardot}{\kern0pt}\ \isavar{W}\ {\isacharparenleft}{\kern0pt}\isavar{gFinEl}\ \isabound{k}\ \isabound{m}{\isacharparenright}{\kern0pt}{\isacharparenright}{\kern0pt}\ {\isasymand}\ {\isacharparenleft}{\kern0pt}{\isasymforall}\isabound{C}\ \isabound{cs}\ \isabound{c}\ \isabound{k}{\isachardot}{\kern0pt}\ \isavar{W}\ \isabound{C}\ {\isasymlongrightarrow}\ {\isacharparenleft}{\kern0pt}{\isasymforall}\isabound{t}{\isasymin}\isaconst{set}\ \isabound{cs}{\isachardot}{\kern0pt}\ \isavar{W}\ \isabound{t}{\isacharparenright}{\kern0pt}\ {\isasymlongrightarrow}\ \isavar{W}\ \isabound{c}\ {\isasymlongrightarrow}\ \isavar{W}\ {\isacharparenleft}{\kern0pt}\isavar{gFinRec}\ \isabound{k}\ \isabound{C}\ \isabound{cs}\ \isabound{c}{\isacharparenright}{\kern0pt}{\isacharparenright}{\kern0pt}{\isacharparenright}{\kern0pt}\ {\isasymand}\ \isavar{W}\ \isavar{gZero}\ {\isasymand}\ {\isacharparenleft}{\kern0pt}{\isasymforall}\isabound{x}{\isachardot}{\kern0pt}\ \isavar{W}\ \isabound{x}\ {\isasymlongrightarrow}\ \isavar{W}\ {\isacharparenleft}{\kern0pt}\isavar{gSuc}\ \isabound{x}{\isacharparenright}{\kern0pt}{\isacharparenright}{\kern0pt}\ {\isasymand}\ {\isacharparenleft}{\kern0pt}{\isasymforall}\isabound{C}\ \isabound{z}\ \isabound{s}\ \isabound{n}{\isachardot}{\kern0pt}\ \isavar{W}\ \isabound{C}\ {\isasymlongrightarrow}\ \isavar{W}\ \isabound{z}\ {\isasymlongrightarrow}\ \isavar{W}\ \isabound{s}\ {\isasymlongrightarrow}\ \isavar{W}\ \isabound{n}\ {\isasymlongrightarrow}\ \isavar{W}\ {\isacharparenleft}{\kern0pt}\isavar{gRec}\ \isabound{C}\ \isabound{z}\ \isabound{s}\ \isabound{n}{\isacharparenright}{\kern0pt}{\isacharparenright}{\kern0pt}}%
}%
\SNIP{Hybrids-Paper-Statements:thm:gml-fpi-def-0}{%
\isakeywordONE{thm}\isamarkupfalse%
\ gml{\isacharunderscore}{\kern0pt}fpi{\isacharunderscore}{\kern0pt}def%
\isanewline%
}%
\SNIP{Hybrids-Paper-Statements:thm:gml-fpi-def-1}{%
\isa{\isaconst{gml{\isacharunderscore}{\kern0pt}fpi}\ \isavar{sS}\ \isavar{sEq}\ \isavar{sMem}\ \isavar{sAll}\ \isavar{W}\ \isavar{HS}\ \isavar{ent}\ \isavar{gPi}\ \isavar{gSig}\ \isavar{gPlus}\ \isavar{gId}\ \isavar{gFin}\ \isavar{gNat}\ \isavar{gLam}\ \isavar{gApp}\ \isavar{gPair}\ \isavar{gSpl}\ \isavar{gInl}\ \isavar{gInr}\ \isavar{gCase}\ \isavar{gRefl}\ \isavar{gFinEl}\ \isavar{gFinRec}\ \isavar{gZero}\ \isavar{gSuc}\ \isavar{gRec}\ {\isasymequiv}\ \isaconst{gml{\isacharunderscore}{\kern0pt}fsig}\ \isavar{sS}\ \isavar{sEq}\ \isavar{sMem}\ \isavar{sAll}\ \isavar{W}\ \isavar{HS}\ \isavar{ent}\ \isavar{gPi}\ \isavar{gSig}\ \isavar{gPlus}\ \isavar{gId}\ \isavar{gFin}\ \isavar{gNat}\ \isavar{gLam}\ \isavar{gApp}\ \isavar{gPair}\ \isavar{gSpl}\ \isavar{gInl}\ \isavar{gInr}\ \isavar{gCase}\ \isavar{gRefl}\ \isavar{gFinEl}\ \isavar{gFinRec}\ \isavar{gZero}\ \isavar{gSuc}\ \isavar{gRec}\ {\isasymand}\ \isaconst{gml{\isacharunderscore}{\kern0pt}api}\ \isavar{sS}\ \isavar{sEq}\ \isavar{sMem}\ \isavar{sAll}\ \isavar{W}\ \isavar{HS}\ \isavar{ent}\ \isavar{gPi}\ \isavar{gLam}\ \isavar{gApp}}%
}%
\SNIP{Hybrids-Paper-Statements:thm:gset-def-0}{%
\isakeywordONE{thm}\isamarkupfalse%
\ gset{\isacharunderscore}{\kern0pt}def%
\isanewline%
}%
\SNIP{Hybrids-Paper-Statements:thm:gset-def-1}{%
\isa{\isaconst{gset}\ \isavar{sS}\ \isavar{sEq}\ \isavar{sMem}\ \isavar{sAll}\ \isavar{ent}\ {\isasymequiv}\ \isaconst{gset{\isacharunderscore}{\kern0pt}sig}\ \isavar{sS}\ \isavar{sEq}\ \isavar{sMem}\ \isavar{sAll}\ {\isasymand}\ \isaconst{gcalc}\ \isavar{ent}\ {\isasymand}\ \isaconst{gset{\isacharunderscore}{\kern0pt}axioms}\ \isavar{sS}\ \isavar{sEq}\ \isavar{sMem}\ \isavar{sAll}\ \isavar{ent}}%
}%
\SNIP{Hybrids-Paper-Statements:thm:gset-axioms-def-0}{%
\isakeywordONE{thm}\isamarkupfalse%
\ gset{\isacharunderscore}{\kern0pt}axioms{\isacharunderscore}{\kern0pt}def%
\isanewline%
}%
\SNIP{Hybrids-Paper-Statements:thm:gset-axioms-def-1}{%
\isa{\isaconst{gset{\isacharunderscore}{\kern0pt}axioms}\ \isavar{sS}\ \isavar{sEq}\ \isavar{sMem}\ \isavar{sAll}\ \isavar{ent}\ {\isasymequiv}\ {\isacharparenleft}{\kern0pt}{\isacharparenleft}{\kern0pt}{\isacharparenleft}{\kern0pt}{\isasymforall}\isabound{{\isasymGamma}}\ \isabound{a}{\isachardot}{\kern0pt}\ \isavar{ent}\ \isabound{{\isasymGamma}}\ {\isacharparenleft}{\kern0pt}\isavar{sS}\ \isabound{a}{\isacharparenright}{\kern0pt}\ {\isasymlongrightarrow}\ \isavar{ent}\ \isabound{{\isasymGamma}}\ {\isacharparenleft}{\kern0pt}\isavar{sEq}\ \isabound{a}\ \isabound{a}{\isacharparenright}{\kern0pt}{\isacharparenright}{\kern0pt}\ {\isasymand}\ {\isacharparenleft}{\kern0pt}{\isasymforall}\isabound{{\isasymGamma}}\ \isabound{a}\ \isabound{b}{\isachardot}{\kern0pt}\ \isavar{ent}\ \isabound{{\isasymGamma}}\ {\isacharparenleft}{\kern0pt}\isavar{sEq}\ \isabound{a}\ \isabound{b}{\isacharparenright}{\kern0pt}\ {\isasymlongrightarrow}\ \isavar{ent}\ \isabound{{\isasymGamma}}\ {\isacharparenleft}{\kern0pt}\isavar{sS}\ \isabound{a}{\isacharparenright}{\kern0pt}{\isacharparenright}{\kern0pt}\ {\isasymand}\ {\isacharparenleft}{\kern0pt}{\isasymforall}\isabound{{\isasymGamma}}\ \isabound{a}\ \isabound{b}{\isachardot}{\kern0pt}\ \isavar{ent}\ \isabound{{\isasymGamma}}\ {\isacharparenleft}{\kern0pt}\isavar{sEq}\ \isabound{a}\ \isabound{b}{\isacharparenright}{\kern0pt}\ {\isasymlongrightarrow}\ \isavar{ent}\ \isabound{{\isasymGamma}}\ {\isacharparenleft}{\kern0pt}\isavar{sS}\ \isabound{b}{\isacharparenright}{\kern0pt}{\isacharparenright}{\kern0pt}{\isacharparenright}{\kern0pt}\ {\isasymand}\ {\isacharparenleft}{\kern0pt}{\isasymforall}\isabound{{\isasymGamma}}\ \isabound{a}\ \isabound{b}\ \isabound{i}\ \isabound{p}{\isachardot}{\kern0pt}\ \isavar{ent}\ \isabound{{\isasymGamma}}\ {\isacharparenleft}{\kern0pt}\isavar{sEq}\ \isabound{a}\ \isabound{b}{\isacharparenright}{\kern0pt}\ {\isasymlongrightarrow}\ \isavar{ent}\ \isabound{{\isasymGamma}}\ {\isacharparenleft}{\kern0pt}{\isacharbrackleft}{\kern0pt}\isabound{i}{\isasymZpinj}\isabound{a}{\isacharbrackright}{\kern0pt}\isabound{p}{\isacharparenright}{\kern0pt}\ {\isasymlongrightarrow}\ \isaconst{rga{\isachardot}{\kern0pt}wft}\ \isabound{p}\ {\isasymlongrightarrow}\ \isavar{ent}\ \isabound{{\isasymGamma}}\ {\isacharparenleft}{\kern0pt}{\isacharbrackleft}{\kern0pt}\isabound{i}{\isasymZpinj}\isabound{b}{\isacharbrackright}{\kern0pt}\isabound{p}{\isacharparenright}{\kern0pt}{\isacharparenright}{\kern0pt}\ {\isasymand}\ {\isacharparenleft}{\kern0pt}{\isasymforall}\isabound{{\isasymGamma}}\ \isabound{a}\ \isabound{b}{\isachardot}{\kern0pt}\ \isavar{ent}\ \isabound{{\isasymGamma}}\ {\isacharparenleft}{\kern0pt}\isavar{sEq}\ \isabound{a}\ \isabound{b}{\isacharparenright}{\kern0pt}\ {\isasymlongrightarrow}\ \isavar{ent}\ \isabound{{\isasymGamma}}\ {\isacharparenleft}{\kern0pt}\isavar{sEq}\ \isabound{b}\ \isabound{a}{\isacharparenright}{\kern0pt}{\isacharparenright}{\kern0pt}\ {\isasymand}\ {\isacharparenleft}{\kern0pt}{\isasymforall}\isabound{{\isasymGamma}}\ \isabound{a}\ \isabound{b}{\isachardot}{\kern0pt}\ \isavar{ent}\ \isabound{{\isasymGamma}}\ {\isacharparenleft}{\kern0pt}\isavar{sS}\ \isabound{a}{\isacharparenright}{\kern0pt}\ {\isasymlongrightarrow}\ \isavar{ent}\ \isabound{{\isasymGamma}}\ {\isacharparenleft}{\kern0pt}\isavar{sS}\ \isabound{b}{\isacharparenright}{\kern0pt}\ {\isasymlongrightarrow}\ \isavar{ent}\ \isabound{{\isasymGamma}}\ {\isacharparenleft}{\kern0pt}\isaconst{rga{\isachardot}{\kern0pt}trmTypeBool}\ {\isacharparenleft}{\kern0pt}\isavar{sEq}\ \isabound{a}\ \isabound{b}{\isacharparenright}{\kern0pt}{\isacharparenright}{\kern0pt}{\isacharparenright}{\kern0pt}{\isacharparenright}{\kern0pt}\ {\isasymand}\ {\isacharparenleft}{\kern0pt}{\isacharparenleft}{\kern0pt}{\isasymforall}\isabound{{\isasymGamma}}\ \isabound{x}\ \isabound{a}{\isachardot}{\kern0pt}\ \isavar{ent}\ \isabound{{\isasymGamma}}\ {\isacharparenleft}{\kern0pt}\isavar{sS}\ \isabound{x}{\isacharparenright}{\kern0pt}\ {\isasymlongrightarrow}\ \isavar{ent}\ \isabound{{\isasymGamma}}\ {\isacharparenleft}{\kern0pt}\isavar{sS}\ \isabound{a}{\isacharparenright}{\kern0pt}\ {\isasymlongrightarrow}\ \isavar{ent}\ \isabound{{\isasymGamma}}\ {\isacharparenleft}{\kern0pt}\isaconst{rga{\isachardot}{\kern0pt}trmTypeBool}\ {\isacharparenleft}{\kern0pt}\isavar{sMem}\ \isabound{x}\ \isabound{a}{\isacharparenright}{\kern0pt}{\isacharparenright}{\kern0pt}{\isacharparenright}{\kern0pt}\ {\isasymand}\ {\isacharparenleft}{\kern0pt}{\isasymforall}\isabound{{\isasymGamma}}\ \isabound{x}\ \isabound{a}{\isachardot}{\kern0pt}\ \isavar{ent}\ \isabound{{\isasymGamma}}\ {\isacharparenleft}{\kern0pt}\isavar{sMem}\ \isabound{x}\ \isabound{a}{\isacharparenright}{\kern0pt}\ {\isasymlongrightarrow}\ \isavar{ent}\ \isabound{{\isasymGamma}}\ {\isacharparenleft}{\kern0pt}\isavar{sS}\ \isabound{a}{\isacharparenright}{\kern0pt}\ {\isasymlongrightarrow}\ \isavar{ent}\ \isabound{{\isasymGamma}}\ {\isacharparenleft}{\kern0pt}\isavar{sS}\ \isabound{x}{\isacharparenright}{\kern0pt}{\isacharparenright}{\kern0pt}\ {\isasymand}\ {\isacharparenleft}{\kern0pt}{\isasymforall}\isabound{{\isasymGamma}}\ \isabound{f}{\isachardot}{\kern0pt}\ \isavar{ent}\ {\isacharparenleft}{\kern0pt}\isavar{sS}\ \isactrlbold v\isactrlsub {\isadigit{0}}\ {\isasymtriangleright}\ {\isasymupharpoonleft}\isabound{{\isasymGamma}}{\isacharparenright}{\kern0pt}\ {\isacharparenleft}{\kern0pt}\isaconst{rga{\isachardot}{\kern0pt}trmApp}\ {\isacharparenleft}{\kern0pt}{\isasymupharpoonleft}\isabound{f}{\isacharparenright}{\kern0pt}\ \isactrlbold v\isactrlsub {\isadigit{0}}{\isacharparenright}{\kern0pt}\ {\isasymlongrightarrow}\ \isavar{ent}\ \isabound{{\isasymGamma}}\ {\isacharparenleft}{\kern0pt}\isavar{sAll}\ \isabound{f}{\isacharparenright}{\kern0pt}{\isacharparenright}{\kern0pt}{\isacharparenright}{\kern0pt}\ {\isasymand}\ {\isacharparenleft}{\kern0pt}{\isasymforall}\isabound{{\isasymGamma}}\ \isabound{f}\ \isabound{a}{\isachardot}{\kern0pt}\ \isavar{ent}\ \isabound{{\isasymGamma}}\ {\isacharparenleft}{\kern0pt}\isavar{sAll}\ \isabound{f}{\isacharparenright}{\kern0pt}\ {\isasymlongrightarrow}\ \isavar{ent}\ \isabound{{\isasymGamma}}\ {\isacharparenleft}{\kern0pt}\isavar{sS}\ \isabound{a}{\isacharparenright}{\kern0pt}\ {\isasymlongrightarrow}\ \isavar{ent}\ \isabound{{\isasymGamma}}\ {\isacharparenleft}{\kern0pt}\isaconst{rga{\isachardot}{\kern0pt}trmApp}\ \isabound{f}\ \isabound{a}{\isacharparenright}{\kern0pt}{\isacharparenright}{\kern0pt}\ {\isasymand}\ {\isacharparenleft}{\kern0pt}{\isasymforall}\isabound{{\isasymGamma}}\ \isabound{f}\ \isabound{a}{\isachardot}{\kern0pt}\ \isavar{ent}\ \isabound{{\isasymGamma}}\ {\isacharparenleft}{\kern0pt}\isaconst{rga{\isachardot}{\kern0pt}trmNeg}\ {\isacharparenleft}{\kern0pt}\isaconst{rga{\isachardot}{\kern0pt}trmApp}\ \isabound{f}\ \isabound{a}{\isacharparenright}{\kern0pt}{\isacharparenright}{\kern0pt}\ {\isasymlongrightarrow}\ \isavar{ent}\ \isabound{{\isasymGamma}}\ {\isacharparenleft}{\kern0pt}\isavar{sS}\ \isabound{a}{\isacharparenright}{\kern0pt}\ {\isasymlongrightarrow}\ \isavar{ent}\ \isabound{{\isasymGamma}}\ {\isacharparenleft}{\kern0pt}\isaconst{rga{\isachardot}{\kern0pt}trmNeg}\ {\isacharparenleft}{\kern0pt}\isavar{sAll}\ \isabound{f}{\isacharparenright}{\kern0pt}{\isacharparenright}{\kern0pt}{\isacharparenright}{\kern0pt}\ {\isasymand}\ {\isacharparenleft}{\kern0pt}{\isasymforall}\isabound{{\isasymGamma}}\ \isabound{f}\ \isabound{c}{\isachardot}{\kern0pt}\ \isavar{ent}\ \isabound{{\isasymGamma}}\ {\isacharparenleft}{\kern0pt}\isaconst{rga{\isachardot}{\kern0pt}trmNeg}\ {\isacharparenleft}{\kern0pt}\isavar{sAll}\ \isabound{f}{\isacharparenright}{\kern0pt}{\isacharparenright}{\kern0pt}\ {\isasymlongrightarrow}\ \isavar{ent}\ {\isacharparenleft}{\kern0pt}\isavar{sS}\ \isactrlbold v\isactrlsub {\isadigit{0}}\ {\isasymtriangleright}\ \isaconst{rga{\isachardot}{\kern0pt}trmNeg}\ {\isacharparenleft}{\kern0pt}\isaconst{rga{\isachardot}{\kern0pt}trmApp}\ {\isacharparenleft}{\kern0pt}{\isasymupharpoonleft}\isabound{f}{\isacharparenright}{\kern0pt}\ \isactrlbold v\isactrlsub {\isadigit{0}}{\isacharparenright}{\kern0pt}\ {\isasymtriangleright}\ {\isasymupharpoonleft}\isabound{{\isasymGamma}}{\isacharparenright}{\kern0pt}\ {\isacharparenleft}{\kern0pt}{\isasymupharpoonleft}\isabound{c}{\isacharparenright}{\kern0pt}\ {\isasymlongrightarrow}\ \isavar{ent}\ \isabound{{\isasymGamma}}\ \isabound{c}{\isacharparenright}{\kern0pt}}%
}%
\SNIP{Hybrids-Paper-Statements:thm:gsetW-bati-def-0}{%
\isakeywordONE{thm}\isamarkupfalse%
\ gsetW{\isacharunderscore}{\kern0pt}bati{\isacharunderscore}{\kern0pt}def%
\isanewline%
}%
\SNIP{Hybrids-Paper-Statements:thm:gsetW-bati-def-1}{%
\isa{\isaconst{gsetW{\isacharunderscore}{\kern0pt}bati}\ \isavar{sS}\ \isavar{sEq}\ \isavar{sMem}\ \isavar{sAll}\ \isavar{W}\ \isavar{HS}\ \isavar{ent}\ {\isasymequiv}\ \isaconst{gsetW}\ \isavar{sS}\ \isavar{sEq}\ \isavar{sMem}\ \isavar{sAll}\ \isavar{W}\ \isavar{HS}\ \isavar{ent}\ {\isasymand}\ \isaconst{gsetW{\isacharunderscore}{\kern0pt}bati{\isacharunderscore}{\kern0pt}axioms}\ \isavar{sS}\ \isavar{sMem}\ \isavar{sAll}\ \isavar{ent}}%
}%
\SNIP{Hybrids-Paper-Statements:thm:gsetW-bati-axioms-def-0}{%
\isakeywordONE{thm}\isamarkupfalse%
\ gsetW{\isacharunderscore}{\kern0pt}bati{\isacharunderscore}{\kern0pt}axioms{\isacharunderscore}{\kern0pt}def%
\isanewline%
}%
\SNIP{Hybrids-Paper-Statements:thm:gsetW-bati-axioms-def-1}{%
\isa{\isaconst{gsetW{\isacharunderscore}{\kern0pt}bati{\isacharunderscore}{\kern0pt}axioms}\ \isavar{sS}\ \isavar{sMem}\ \isavar{sAll}\ \isavar{ent}\ {\isasymequiv}\ {\isasymforall}\isabound{{\isasymGamma}}\ \isabound{a}\ \isabound{f}{\isachardot}{\kern0pt}\ \isavar{ent}\ \isabound{{\isasymGamma}}\ {\isacharparenleft}{\kern0pt}\isavar{sS}\ \isabound{a}{\isacharparenright}{\kern0pt}\ {\isasymlongrightarrow}\ \isavar{ent}\ \isabound{{\isasymGamma}}\ {\isacharparenleft}{\kern0pt}\isaconst{gset{\isacharunderscore}{\kern0pt}ops{\isachardot}{\kern0pt}sBall}\ \isavar{sMem}\ \isavar{sAll}\ \isabound{a}\ {\isacharparenleft}{\kern0pt}\isactrlbold {\isasymlambda}\isaconst{rga{\isachardot}{\kern0pt}trmTypeBool}\ {\isacharparenleft}{\kern0pt}\isaconst{rga{\isachardot}{\kern0pt}trmApp}\ {\isacharparenleft}{\kern0pt}{\isasymupharpoonleft}\isabound{f}{\isacharparenright}{\kern0pt}\ \isactrlbold v\isactrlsub {\isadigit{0}}{\isacharparenright}{\kern0pt}{\isacharparenright}{\kern0pt}{\isacharparenright}{\kern0pt}\ {\isasymlongrightarrow}\ \isavar{ent}\ \isabound{{\isasymGamma}}\ {\isacharparenleft}{\kern0pt}\isaconst{rga{\isachardot}{\kern0pt}trmTypeBool}\ {\isacharparenleft}{\kern0pt}\isaconst{gset{\isacharunderscore}{\kern0pt}ops{\isachardot}{\kern0pt}sBall}\ \isavar{sMem}\ \isavar{sAll}\ \isabound{a}\ \isabound{f}{\isacharparenright}{\kern0pt}{\isacharparenright}{\kern0pt}}%
}%
\SNIP{Hybrids-Paper-Statements:thm:gset-bati-def-0}{%
\isakeywordONE{thm}\isamarkupfalse%
\ gset{\isacharunderscore}{\kern0pt}bati{\isacharunderscore}{\kern0pt}def%
\isanewline%
}%
\SNIP{Hybrids-Paper-Statements:thm:gset-bati-def-1}{%
\isa{\isaconst{gset{\isacharunderscore}{\kern0pt}bati}\ \isavar{sS}\ \isavar{sEq}\ \isavar{sMem}\ \isavar{sAll}\ \isavar{ent}\ {\isasymequiv}\ \isaconst{gset}\ \isavar{sS}\ \isavar{sEq}\ \isavar{sMem}\ \isavar{sAll}\ \isavar{ent}\ {\isasymand}\ \isaconst{gset{\isacharunderscore}{\kern0pt}bati{\isacharunderscore}{\kern0pt}axioms}\ \isavar{sS}\ \isavar{sMem}\ \isavar{sAll}\ \isavar{ent}}%
}%
\SNIP{Hybrids-Paper-Statements:thm:gset-bati-axioms-def-0}{%
\isakeywordONE{thm}\isamarkupfalse%
\ gset{\isacharunderscore}{\kern0pt}bati{\isacharunderscore}{\kern0pt}axioms{\isacharunderscore}{\kern0pt}def%
\isanewline%
}%
\SNIP{Hybrids-Paper-Statements:thm:gset-bati-axioms-def-1}{%
\isa{\isaconst{gset{\isacharunderscore}{\kern0pt}bati{\isacharunderscore}{\kern0pt}axioms}\ \isavar{sS}\ \isavar{sMem}\ \isavar{sAll}\ \isavar{ent}\ {\isasymequiv}\ {\isasymforall}\isabound{{\isasymGamma}}\ \isabound{a}\ \isabound{f}{\isachardot}{\kern0pt}\ \isavar{ent}\ \isabound{{\isasymGamma}}\ {\isacharparenleft}{\kern0pt}\isavar{sS}\ \isabound{a}{\isacharparenright}{\kern0pt}\ {\isasymlongrightarrow}\ \isavar{ent}\ \isabound{{\isasymGamma}}\ {\isacharparenleft}{\kern0pt}\isaconst{gset{\isacharunderscore}{\kern0pt}ops{\isachardot}{\kern0pt}sBall}\ \isavar{sMem}\ \isavar{sAll}\ \isabound{a}\ {\isacharparenleft}{\kern0pt}\isactrlbold {\isasymlambda}\isaconst{rga{\isachardot}{\kern0pt}trmTypeBool}\ {\isacharparenleft}{\kern0pt}\isaconst{rga{\isachardot}{\kern0pt}trmApp}\ {\isacharparenleft}{\kern0pt}{\isasymupharpoonleft}\isabound{f}{\isacharparenright}{\kern0pt}\ \isactrlbold v\isactrlsub {\isadigit{0}}{\isacharparenright}{\kern0pt}{\isacharparenright}{\kern0pt}{\isacharparenright}{\kern0pt}\ {\isasymlongrightarrow}\ \isavar{ent}\ \isabound{{\isasymGamma}}\ {\isacharparenleft}{\kern0pt}\isaconst{rga{\isachardot}{\kern0pt}trmTypeBool}\ {\isacharparenleft}{\kern0pt}\isaconst{gset{\isacharunderscore}{\kern0pt}ops{\isachardot}{\kern0pt}sBall}\ \isavar{sMem}\ \isavar{sAll}\ \isabound{a}\ \isabound{f}{\isacharparenright}{\kern0pt}{\isacharparenright}{\kern0pt}}%
}%
\SNIP{Hybrids-Paper-Statements:thm:gsetW-choice-def-0}{%
\isakeywordONE{thm}\isamarkupfalse%
\ gsetW{\isacharunderscore}{\kern0pt}choice{\isacharunderscore}{\kern0pt}def%
\isanewline%
}%
\SNIP{Hybrids-Paper-Statements:thm:gsetW-choice-def-1}{%
\isa{\isaconst{gsetW{\isacharunderscore}{\kern0pt}choice}\ \isavar{sS}\ \isavar{sEq}\ \isavar{sMem}\ \isavar{sAll}\ \isavar{W}\ \isavar{HS}\ \isavar{ent}\ \isavar{sCh}\ {\isasymequiv}\ \isaconst{gsetW}\ \isavar{sS}\ \isavar{sEq}\ \isavar{sMem}\ \isavar{sAll}\ \isavar{W}\ \isavar{HS}\ \isavar{ent}\ {\isasymand}\ \isaconst{gsetW{\isacharunderscore}{\kern0pt}choice{\isacharunderscore}{\kern0pt}axioms}\ \isavar{sS}\ \isavar{sAll}\ \isavar{W}\ \isavar{ent}\ \isavar{sCh}}%
}%
\SNIP{Hybrids-Paper-Statements:thm:gsetW-choice-axioms-def-0}{%
\isakeywordONE{thm}\isamarkupfalse%
\ gsetW{\isacharunderscore}{\kern0pt}choice{\isacharunderscore}{\kern0pt}axioms{\isacharunderscore}{\kern0pt}def%
\isanewline%
}%
\SNIP{Hybrids-Paper-Statements:thm:gsetW-choice-axioms-def-1}{%
\isa{\isaconst{gsetW{\isacharunderscore}{\kern0pt}choice{\isacharunderscore}{\kern0pt}axioms}\ \isavar{sS}\ \isavar{sAll}\ \isavar{W}\ \isavar{ent}\ \isavar{sCh}\ {\isasymequiv}\ {\isacharparenleft}{\kern0pt}{\isacharparenleft}{\kern0pt}{\isasymforall}\isabound{g}\ \isabound{f}{\isachardot}{\kern0pt}\ \isabound{g}\ {\isasymdownharpoonleft}\ \isavar{sCh}\ \isabound{f}\ {\isacharequal}{\kern0pt}\ \isavar{sCh}\ {\isacharparenleft}{\kern0pt}\isabound{g}\ {\isasymdownharpoonleft}\ \isabound{f}{\isacharparenright}{\kern0pt}{\isacharparenright}{\kern0pt}\ {\isasymand}\ {\isacharparenleft}{\kern0pt}{\isasymforall}\isabound{f}{\isachardot}{\kern0pt}\ \isavar{W}\ {\isacharparenleft}{\kern0pt}\isavar{sCh}\ \isabound{f}{\isacharparenright}{\kern0pt}\ {\isacharequal}{\kern0pt}\ \isavar{W}\ \isabound{f}{\isacharparenright}{\kern0pt}{\isacharparenright}{\kern0pt}\ {\isasymand}\ {\isacharparenleft}{\kern0pt}{\isasymforall}\isabound{{\isasymGamma}}\ \isabound{f}{\isachardot}{\kern0pt}\ \isavar{ent}\ \isabound{{\isasymGamma}}\ {\isacharparenleft}{\kern0pt}\isavar{sAll}\ {\isacharparenleft}{\kern0pt}\isactrlbold {\isasymlambda}\isaconst{rga{\isachardot}{\kern0pt}trmTypeBool}\ {\isacharparenleft}{\kern0pt}\isaconst{rga{\isachardot}{\kern0pt}trmApp}\ {\isacharparenleft}{\kern0pt}{\isasymupharpoonleft}\isabound{f}{\isacharparenright}{\kern0pt}\ \isactrlbold v\isactrlsub {\isadigit{0}}{\isacharparenright}{\kern0pt}{\isacharparenright}{\kern0pt}{\isacharparenright}{\kern0pt}\ {\isasymlongrightarrow}\ \isavar{ent}\ \isabound{{\isasymGamma}}\ {\isacharparenleft}{\kern0pt}\isaconst{gset{\isacharunderscore}{\kern0pt}ops{\isachardot}{\kern0pt}sEx}\ \isavar{sAll}\ \isabound{f}{\isacharparenright}{\kern0pt}\ {\isasymlongrightarrow}\ \isavar{ent}\ \isabound{{\isasymGamma}}\ {\isacharparenleft}{\kern0pt}\isavar{sS}\ {\isacharparenleft}{\kern0pt}\isavar{sCh}\ \isabound{f}{\isacharparenright}{\kern0pt}{\isacharparenright}{\kern0pt}{\isacharparenright}{\kern0pt}\ {\isasymand}\ {\isacharparenleft}{\kern0pt}{\isasymforall}\isabound{{\isasymGamma}}\ \isabound{f}{\isachardot}{\kern0pt}\ \isavar{ent}\ \isabound{{\isasymGamma}}\ {\isacharparenleft}{\kern0pt}\isavar{sAll}\ {\isacharparenleft}{\kern0pt}\isactrlbold {\isasymlambda}\isaconst{rga{\isachardot}{\kern0pt}trmTypeBool}\ {\isacharparenleft}{\kern0pt}\isaconst{rga{\isachardot}{\kern0pt}trmApp}\ {\isacharparenleft}{\kern0pt}{\isasymupharpoonleft}\isabound{f}{\isacharparenright}{\kern0pt}\ \isactrlbold v\isactrlsub {\isadigit{0}}{\isacharparenright}{\kern0pt}{\isacharparenright}{\kern0pt}{\isacharparenright}{\kern0pt}\ {\isasymlongrightarrow}\ \isavar{ent}\ \isabound{{\isasymGamma}}\ {\isacharparenleft}{\kern0pt}\isaconst{gset{\isacharunderscore}{\kern0pt}ops{\isachardot}{\kern0pt}sEx}\ \isavar{sAll}\ \isabound{f}{\isacharparenright}{\kern0pt}\ {\isasymlongrightarrow}\ \isavar{ent}\ \isabound{{\isasymGamma}}\ {\isacharparenleft}{\kern0pt}\isaconst{rga{\isachardot}{\kern0pt}trmApp}\ \isabound{f}\ {\isacharparenleft}{\kern0pt}\isavar{sCh}\ \isabound{f}{\isacharparenright}{\kern0pt}{\isacharparenright}{\kern0pt}{\isacharparenright}{\kern0pt}}%
}%
\SNIP{Hybrids-Paper-Statements:thm:gset-choice-def-0}{%
\isakeywordONE{thm}\isamarkupfalse%
\ gset{\isacharunderscore}{\kern0pt}choice{\isacharunderscore}{\kern0pt}def%
\isanewline%
}%
\SNIP{Hybrids-Paper-Statements:thm:gset-choice-def-1}{%
\isa{\isaconst{gset{\isacharunderscore}{\kern0pt}choice}\ \isavar{sS}\ \isavar{sEq}\ \isavar{sMem}\ \isavar{sAll}\ \isavar{ent}\ \isavar{sCh}\ {\isasymequiv}\ \isaconst{gset}\ \isavar{sS}\ \isavar{sEq}\ \isavar{sMem}\ \isavar{sAll}\ \isavar{ent}\ {\isasymand}\ \isaconst{gset{\isacharunderscore}{\kern0pt}choice{\isacharunderscore}{\kern0pt}axioms}\ \isavar{sS}\ \isavar{sAll}\ \isavar{ent}\ \isavar{sCh}}%
}%
\SNIP{Hybrids-Paper-Statements:thm:gset-choice-axioms-def-0}{%
\isakeywordONE{thm}\isamarkupfalse%
\ gset{\isacharunderscore}{\kern0pt}choice{\isacharunderscore}{\kern0pt}axioms{\isacharunderscore}{\kern0pt}def%
\isanewline%
}%
\SNIP{Hybrids-Paper-Statements:thm:gset-choice-axioms-def-1}{%
\isa{\isaconst{gset{\isacharunderscore}{\kern0pt}choice{\isacharunderscore}{\kern0pt}axioms}\ \isavar{sS}\ \isavar{sAll}\ \isavar{ent}\ \isavar{sCh}\ {\isasymequiv}\ {\isacharparenleft}{\kern0pt}{\isacharparenleft}{\kern0pt}{\isasymforall}\isabound{g}\ \isabound{f}{\isachardot}{\kern0pt}\ \isabound{g}\ {\isasymdownharpoonleft}\ \isavar{sCh}\ \isabound{f}\ {\isacharequal}{\kern0pt}\ \isavar{sCh}\ {\isacharparenleft}{\kern0pt}\isabound{g}\ {\isasymdownharpoonleft}\ \isabound{f}{\isacharparenright}{\kern0pt}{\isacharparenright}{\kern0pt}\ {\isasymand}\ {\isacharparenleft}{\kern0pt}{\isasymforall}\isabound{f}{\isachardot}{\kern0pt}\ \isaconst{rga{\isachardot}{\kern0pt}wft}\ {\isacharparenleft}{\kern0pt}\isavar{sCh}\ \isabound{f}{\isacharparenright}{\kern0pt}\ {\isacharequal}{\kern0pt}\ \isaconst{rga{\isachardot}{\kern0pt}wft}\ \isabound{f}{\isacharparenright}{\kern0pt}{\isacharparenright}{\kern0pt}\ {\isasymand}\ {\isacharparenleft}{\kern0pt}{\isasymforall}\isabound{{\isasymGamma}}\ \isabound{f}{\isachardot}{\kern0pt}\ \isavar{ent}\ \isabound{{\isasymGamma}}\ {\isacharparenleft}{\kern0pt}\isavar{sAll}\ {\isacharparenleft}{\kern0pt}\isactrlbold {\isasymlambda}\isaconst{rga{\isachardot}{\kern0pt}trmTypeBool}\ {\isacharparenleft}{\kern0pt}\isaconst{rga{\isachardot}{\kern0pt}trmApp}\ {\isacharparenleft}{\kern0pt}{\isasymupharpoonleft}\isabound{f}{\isacharparenright}{\kern0pt}\ \isactrlbold v\isactrlsub {\isadigit{0}}{\isacharparenright}{\kern0pt}{\isacharparenright}{\kern0pt}{\isacharparenright}{\kern0pt}\ {\isasymlongrightarrow}\ \isavar{ent}\ \isabound{{\isasymGamma}}\ {\isacharparenleft}{\kern0pt}\isaconst{gset{\isacharunderscore}{\kern0pt}ops{\isachardot}{\kern0pt}sEx}\ \isavar{sAll}\ \isabound{f}{\isacharparenright}{\kern0pt}\ {\isasymlongrightarrow}\ \isavar{ent}\ \isabound{{\isasymGamma}}\ {\isacharparenleft}{\kern0pt}\isavar{sS}\ {\isacharparenleft}{\kern0pt}\isavar{sCh}\ \isabound{f}{\isacharparenright}{\kern0pt}{\isacharparenright}{\kern0pt}{\isacharparenright}{\kern0pt}\ {\isasymand}\ {\isacharparenleft}{\kern0pt}{\isasymforall}\isabound{{\isasymGamma}}\ \isabound{f}{\isachardot}{\kern0pt}\ \isavar{ent}\ \isabound{{\isasymGamma}}\ {\isacharparenleft}{\kern0pt}\isavar{sAll}\ {\isacharparenleft}{\kern0pt}\isactrlbold {\isasymlambda}\isaconst{rga{\isachardot}{\kern0pt}trmTypeBool}\ {\isacharparenleft}{\kern0pt}\isaconst{rga{\isachardot}{\kern0pt}trmApp}\ {\isacharparenleft}{\kern0pt}{\isasymupharpoonleft}\isabound{f}{\isacharparenright}{\kern0pt}\ \isactrlbold v\isactrlsub {\isadigit{0}}{\isacharparenright}{\kern0pt}{\isacharparenright}{\kern0pt}{\isacharparenright}{\kern0pt}\ {\isasymlongrightarrow}\ \isavar{ent}\ \isabound{{\isasymGamma}}\ {\isacharparenleft}{\kern0pt}\isaconst{gset{\isacharunderscore}{\kern0pt}ops{\isachardot}{\kern0pt}sEx}\ \isavar{sAll}\ \isabound{f}{\isacharparenright}{\kern0pt}\ {\isasymlongrightarrow}\ \isavar{ent}\ \isabound{{\isasymGamma}}\ {\isacharparenleft}{\kern0pt}\isaconst{rga{\isachardot}{\kern0pt}trmApp}\ \isabound{f}\ {\isacharparenleft}{\kern0pt}\isavar{sCh}\ \isabound{f}{\isacharparenright}{\kern0pt}{\isacharparenright}{\kern0pt}{\isacharparenright}{\kern0pt}}%
}%
\SNIP{Hybrids-Paper-Statements:thm:gset-empty-def-0}{%
\isakeywordONE{thm}\isamarkupfalse%
\ gset{\isacharunderscore}{\kern0pt}empty{\isacharunderscore}{\kern0pt}def%
\isanewline%
}%
\SNIP{Hybrids-Paper-Statements:thm:gset-empty-def-1}{%
\isa{\isaconst{gset{\isacharunderscore}{\kern0pt}empty}\ \isavar{sS}\ \isavar{sEq}\ \isavar{sMem}\ \isavar{sAll}\ \isavar{ent}\ \isavar{sEmp}\ {\isasymequiv}\ \isaconst{gset}\ \isavar{sS}\ \isavar{sEq}\ \isavar{sMem}\ \isavar{sAll}\ \isavar{ent}\ {\isasymand}\ \isaconst{gset{\isacharunderscore}{\kern0pt}empty{\isacharunderscore}{\kern0pt}axioms}\ \isavar{sS}\ \isavar{sMem}\ \isavar{ent}\ \isavar{sEmp}}%
}%
\SNIP{Hybrids-Paper-Statements:thm:gset-empty-axioms-def-0}{%
\isakeywordONE{thm}\isamarkupfalse%
\ gset{\isacharunderscore}{\kern0pt}empty{\isacharunderscore}{\kern0pt}axioms{\isacharunderscore}{\kern0pt}def%
\isanewline%
}%
\SNIP{Hybrids-Paper-Statements:thm:gset-empty-axioms-def-1}{%
\isa{\isaconst{gset{\isacharunderscore}{\kern0pt}empty{\isacharunderscore}{\kern0pt}axioms}\ \isavar{sS}\ \isavar{sMem}\ \isavar{ent}\ \isavar{sEmp}\ {\isasymequiv}\ {\isacharparenleft}{\kern0pt}{\isacharparenleft}{\kern0pt}{\isasymforall}\isabound{g}{\isachardot}{\kern0pt}\ \isabound{g}\ {\isasymdownharpoonleft}\ \isavar{sEmp}\ {\isacharequal}{\kern0pt}\ \isavar{sEmp}{\isacharparenright}{\kern0pt}\ {\isasymand}\ \isaconst{rga{\isachardot}{\kern0pt}wft}\ \isavar{sEmp}{\isacharparenright}{\kern0pt}\ {\isasymand}\ {\isacharparenleft}{\kern0pt}{\isasymforall}\isabound{{\isasymGamma}}{\isachardot}{\kern0pt}\ \isavar{ent}\ \isabound{{\isasymGamma}}\ {\isacharparenleft}{\kern0pt}\isavar{sS}\ \isavar{sEmp}{\isacharparenright}{\kern0pt}{\isacharparenright}{\kern0pt}\ {\isasymand}\ {\isacharparenleft}{\kern0pt}{\isasymforall}\isabound{{\isasymGamma}}\ \isabound{x}{\isachardot}{\kern0pt}\ \isavar{ent}\ \isabound{{\isasymGamma}}\ {\isacharparenleft}{\kern0pt}\isavar{sS}\ \isabound{x}{\isacharparenright}{\kern0pt}\ {\isasymlongrightarrow}\ \isavar{ent}\ \isabound{{\isasymGamma}}\ {\isacharparenleft}{\kern0pt}\isaconst{rga{\isachardot}{\kern0pt}trmNeg}\ {\isacharparenleft}{\kern0pt}\isavar{sMem}\ \isabound{x}\ \isavar{sEmp}{\isacharparenright}{\kern0pt}{\isacharparenright}{\kern0pt}{\isacharparenright}{\kern0pt}}%
}%
\SNIP{Hybrids-Paper-Statements:thm:gsetW-conv-def-0}{%
\isakeywordONE{thm}\isamarkupfalse%
\ gsetW{\isacharunderscore}{\kern0pt}conv{\isacharunderscore}{\kern0pt}def%
\isanewline%
}%
\SNIP{Hybrids-Paper-Statements:thm:gsetW-conv-def-1}{%
\isa{\isaconst{gsetW{\isacharunderscore}{\kern0pt}conv}\ \isavar{sS}\ \isavar{sEq}\ \isavar{sMem}\ \isavar{sAll}\ \isavar{W}\ \isavar{HS}\ \isavar{ent}\ {\isasymequiv}\ \isaconst{gsetW}\ \isavar{sS}\ \isavar{sEq}\ \isavar{sMem}\ \isavar{sAll}\ \isavar{W}\ \isavar{HS}\ \isavar{ent}\ {\isasymand}\ \isaconst{gsetW{\isacharunderscore}{\kern0pt}conv{\isacharunderscore}{\kern0pt}axioms}\ \isavar{sS}\ \isavar{sEq}\ \isavar{HS}\ \isavar{ent}}%
}%
\SNIP{Hybrids-Paper-Statements:thm:gsetW-conv-axioms-def-0}{%
\isakeywordONE{thm}\isamarkupfalse%
\ gsetW{\isacharunderscore}{\kern0pt}conv{\isacharunderscore}{\kern0pt}axioms{\isacharunderscore}{\kern0pt}def%
\isanewline%
}%
\SNIP{Hybrids-Paper-Statements:thm:gsetW-conv-axioms-def-1}{%
\isa{\isaconst{gsetW{\isacharunderscore}{\kern0pt}conv{\isacharunderscore}{\kern0pt}axioms}\ \isavar{sS}\ \isavar{sEq}\ \isavar{HS}\ \isavar{ent}\ {\isasymequiv}\ {\isasymforall}\isabound{t}\ \isabound{t{\isacharprime}{\kern0pt}}\ \isabound{{\isasymGamma}}{\isachardot}{\kern0pt}\ \isavar{HS}\ \isabound{t}\ \isabound{t{\isacharprime}{\kern0pt}}\ {\isasymlongrightarrow}\ \isavar{ent}\ \isabound{{\isasymGamma}}\ {\isacharparenleft}{\kern0pt}\isavar{sS}\ \isabound{t{\isacharprime}{\kern0pt}}{\isacharparenright}{\kern0pt}\ {\isasymlongrightarrow}\ \isavar{ent}\ \isabound{{\isasymGamma}}\ {\isacharparenleft}{\kern0pt}\isavar{sEq}\ \isabound{t}\ \isabound{t{\isacharprime}{\kern0pt}}{\isacharparenright}{\kern0pt}}%
}%
\SNIP{Hybrids-Paper-Statements:thm:gset-conv-def-0}{%
\isakeywordONE{thm}\isamarkupfalse%
\ gset{\isacharunderscore}{\kern0pt}conv{\isacharunderscore}{\kern0pt}def%
\isanewline%
}%
\SNIP{Hybrids-Paper-Statements:thm:gset-conv-def-1}{%
\isa{\isaconst{gset{\isacharunderscore}{\kern0pt}conv}\ \isavar{sS}\ \isavar{sEq}\ \isavar{sMem}\ \isavar{sAll}\ \isavar{ent}\ {\isasymequiv}\ \isaconst{gset}\ \isavar{sS}\ \isavar{sEq}\ \isavar{sMem}\ \isavar{sAll}\ \isavar{ent}\ {\isasymand}\ \isaconst{gset{\isacharunderscore}{\kern0pt}conv{\isacharunderscore}{\kern0pt}axioms}\ \isavar{sS}\ \isavar{sEq}\ \isavar{ent}}%
}%
\SNIP{Hybrids-Paper-Statements:thm:gset-conv-axioms-def-0}{%
\isakeywordONE{thm}\isamarkupfalse%
\ gset{\isacharunderscore}{\kern0pt}conv{\isacharunderscore}{\kern0pt}axioms{\isacharunderscore}{\kern0pt}def%
\isanewline%
}%
\SNIP{Hybrids-Paper-Statements:thm:gset-conv-axioms-def-1}{%
\isa{\isaconst{gset{\isacharunderscore}{\kern0pt}conv{\isacharunderscore}{\kern0pt}axioms}\ \isavar{sS}\ \isavar{sEq}\ \isavar{ent}\ {\isasymequiv}\ {\isasymforall}\isabound{t}\ \isabound{t{\isacharprime}{\kern0pt}}\ \isabound{{\isasymGamma}}{\isachardot}{\kern0pt}\ \isaconst{rga{\isachardot}{\kern0pt}hstep}\ \isabound{t}\ \isabound{t{\isacharprime}{\kern0pt}}\ {\isasymlongrightarrow}\ \isavar{ent}\ \isabound{{\isasymGamma}}\ {\isacharparenleft}{\kern0pt}\isavar{sS}\ \isabound{t{\isacharprime}{\kern0pt}}{\isacharparenright}{\kern0pt}\ {\isasymlongrightarrow}\ \isavar{ent}\ \isabound{{\isasymGamma}}\ {\isacharparenleft}{\kern0pt}\isavar{sEq}\ \isabound{t}\ \isabound{t{\isacharprime}{\kern0pt}}{\isacharparenright}{\kern0pt}}%
}%
\SNIP{Hybrids-Paper-Statements:thm:gsetW-ext-def-0}{%
\isakeywordONE{thm}\isamarkupfalse%
\ gsetW{\isacharunderscore}{\kern0pt}ext{\isacharunderscore}{\kern0pt}def%
\isanewline%
}%
\SNIP{Hybrids-Paper-Statements:thm:gsetW-ext-def-1}{%
\isa{\isaconst{gsetW{\isacharunderscore}{\kern0pt}ext}\ \isavar{sS}\ \isavar{sEq}\ \isavar{sMem}\ \isavar{sAll}\ \isavar{W}\ \isavar{HS}\ \isavar{ent}\ {\isasymequiv}\ \isaconst{gsetW}\ \isavar{sS}\ \isavar{sEq}\ \isavar{sMem}\ \isavar{sAll}\ \isavar{W}\ \isavar{HS}\ \isavar{ent}\ {\isasymand}\ \isaconst{gsetW{\isacharunderscore}{\kern0pt}ext{\isacharunderscore}{\kern0pt}axioms}\ \isavar{sS}\ \isavar{sEq}\ \isavar{sMem}\ \isavar{sAll}\ \isavar{ent}}%
}%
\SNIP{Hybrids-Paper-Statements:thm:gsetW-ext-axioms-def-0}{%
\isakeywordONE{thm}\isamarkupfalse%
\ gsetW{\isacharunderscore}{\kern0pt}ext{\isacharunderscore}{\kern0pt}axioms{\isacharunderscore}{\kern0pt}def%
\isanewline%
}%
\SNIP{Hybrids-Paper-Statements:thm:gsetW-ext-axioms-def-1}{%
\isa{\isaconst{gsetW{\isacharunderscore}{\kern0pt}ext{\isacharunderscore}{\kern0pt}axioms}\ \isavar{sS}\ \isavar{sEq}\ \isavar{sMem}\ \isavar{sAll}\ \isavar{ent}\ {\isasymequiv}\ {\isasymforall}\isabound{{\isasymGamma}}\ \isabound{a}\ \isabound{b}{\isachardot}{\kern0pt}\ \isavar{ent}\ \isabound{{\isasymGamma}}\ {\isacharparenleft}{\kern0pt}\isavar{sS}\ \isabound{a}{\isacharparenright}{\kern0pt}\ {\isasymlongrightarrow}\ \isavar{ent}\ \isabound{{\isasymGamma}}\ {\isacharparenleft}{\kern0pt}\isavar{sS}\ \isabound{b}{\isacharparenright}{\kern0pt}\ {\isasymlongrightarrow}\ \isavar{ent}\ \isabound{{\isasymGamma}}\ {\isacharparenleft}{\kern0pt}\isavar{sAll}\ {\isacharparenleft}{\kern0pt}\isactrlbold {\isasymlambda}\isaconst{rga{\isachardot}{\kern0pt}trmIff}\ {\isacharparenleft}{\kern0pt}\isavar{sMem}\ \isactrlbold v\isactrlsub {\isadigit{0}}\ {\isacharparenleft}{\kern0pt}{\isasymupharpoonleft}\isabound{a}{\isacharparenright}{\kern0pt}{\isacharparenright}{\kern0pt}\ {\isacharparenleft}{\kern0pt}\isavar{sMem}\ \isactrlbold v\isactrlsub {\isadigit{0}}\ {\isacharparenleft}{\kern0pt}{\isasymupharpoonleft}\isabound{b}{\isacharparenright}{\kern0pt}{\isacharparenright}{\kern0pt}{\isacharparenright}{\kern0pt}{\isacharparenright}{\kern0pt}\ {\isasymlongrightarrow}\ \isavar{ent}\ \isabound{{\isasymGamma}}\ {\isacharparenleft}{\kern0pt}\isavar{sEq}\ \isabound{a}\ \isabound{b}{\isacharparenright}{\kern0pt}}%
}%
\SNIP{Hybrids-Paper-Statements:thm:gset-ext-def-0}{%
\isakeywordONE{thm}\isamarkupfalse%
\ gset{\isacharunderscore}{\kern0pt}ext{\isacharunderscore}{\kern0pt}def%
\isanewline%
}%
\SNIP{Hybrids-Paper-Statements:thm:gset-ext-def-1}{%
\isa{\isaconst{gset{\isacharunderscore}{\kern0pt}ext}\ \isavar{sS}\ \isavar{sEq}\ \isavar{sMem}\ \isavar{sAll}\ \isavar{ent}\ {\isasymequiv}\ \isaconst{gset}\ \isavar{sS}\ \isavar{sEq}\ \isavar{sMem}\ \isavar{sAll}\ \isavar{ent}\ {\isasymand}\ \isaconst{gset{\isacharunderscore}{\kern0pt}ext{\isacharunderscore}{\kern0pt}axioms}\ \isavar{sS}\ \isavar{sEq}\ \isavar{sMem}\ \isavar{sAll}\ \isavar{ent}}%
}%
\SNIP{Hybrids-Paper-Statements:thm:gset-ext-axioms-def-0}{%
\isakeywordONE{thm}\isamarkupfalse%
\ gset{\isacharunderscore}{\kern0pt}ext{\isacharunderscore}{\kern0pt}axioms{\isacharunderscore}{\kern0pt}def%
\isanewline%
}%
\SNIP{Hybrids-Paper-Statements:thm:gset-ext-axioms-def-1}{%
\isa{\isaconst{gset{\isacharunderscore}{\kern0pt}ext{\isacharunderscore}{\kern0pt}axioms}\ \isavar{sS}\ \isavar{sEq}\ \isavar{sMem}\ \isavar{sAll}\ \isavar{ent}\ {\isasymequiv}\ {\isasymforall}\isabound{{\isasymGamma}}\ \isabound{a}\ \isabound{b}{\isachardot}{\kern0pt}\ \isavar{ent}\ \isabound{{\isasymGamma}}\ {\isacharparenleft}{\kern0pt}\isavar{sS}\ \isabound{a}{\isacharparenright}{\kern0pt}\ {\isasymlongrightarrow}\ \isavar{ent}\ \isabound{{\isasymGamma}}\ {\isacharparenleft}{\kern0pt}\isavar{sS}\ \isabound{b}{\isacharparenright}{\kern0pt}\ {\isasymlongrightarrow}\ \isavar{ent}\ \isabound{{\isasymGamma}}\ {\isacharparenleft}{\kern0pt}\isavar{sAll}\ {\isacharparenleft}{\kern0pt}\isactrlbold {\isasymlambda}\isaconst{rga{\isachardot}{\kern0pt}trmIff}\ {\isacharparenleft}{\kern0pt}\isavar{sMem}\ \isactrlbold v\isactrlsub {\isadigit{0}}\ {\isacharparenleft}{\kern0pt}{\isasymupharpoonleft}\isabound{a}{\isacharparenright}{\kern0pt}{\isacharparenright}{\kern0pt}\ {\isacharparenleft}{\kern0pt}\isavar{sMem}\ \isactrlbold v\isactrlsub {\isadigit{0}}\ {\isacharparenleft}{\kern0pt}{\isasymupharpoonleft}\isabound{b}{\isacharparenright}{\kern0pt}{\isacharparenright}{\kern0pt}{\isacharparenright}{\kern0pt}{\isacharparenright}{\kern0pt}\ {\isasymlongrightarrow}\ \isavar{ent}\ \isabound{{\isasymGamma}}\ {\isacharparenleft}{\kern0pt}\isavar{sEq}\ \isabound{a}\ \isabound{b}{\isacharparenright}{\kern0pt}}%
}%
\SNIP{Hybrids-Paper-Statements:thm:gsetW-pow-def-0}{%
\isakeywordONE{thm}\isamarkupfalse%
\ gsetW{\isacharunderscore}{\kern0pt}pow{\isacharunderscore}{\kern0pt}def%
\isanewline%
}%
\SNIP{Hybrids-Paper-Statements:thm:gsetW-pow-def-1}{%
\isa{\isaconst{gsetW{\isacharunderscore}{\kern0pt}pow}\ \isavar{sS}\ \isavar{sEq}\ \isavar{sMem}\ \isavar{sAll}\ \isavar{W}\ \isavar{HS}\ \isavar{ent}\ \isavar{sPow}\ {\isasymequiv}\ \isaconst{gsetW}\ \isavar{sS}\ \isavar{sEq}\ \isavar{sMem}\ \isavar{sAll}\ \isavar{W}\ \isavar{HS}\ \isavar{ent}\ {\isasymand}\ \isaconst{gsetW{\isacharunderscore}{\kern0pt}pow{\isacharunderscore}{\kern0pt}axioms}\ \isavar{sS}\ \isavar{sMem}\ \isavar{sAll}\ \isavar{W}\ \isavar{ent}\ \isavar{sPow}}%
}%
\SNIP{Hybrids-Paper-Statements:thm:gsetW-pow-axioms-def-0}{%
\isakeywordONE{thm}\isamarkupfalse%
\ gsetW{\isacharunderscore}{\kern0pt}pow{\isacharunderscore}{\kern0pt}axioms{\isacharunderscore}{\kern0pt}def%
\isanewline%
}%
\SNIP{Hybrids-Paper-Statements:thm:gsetW-pow-axioms-def-1}{%
\isa{\isaconst{gsetW{\isacharunderscore}{\kern0pt}pow{\isacharunderscore}{\kern0pt}axioms}\ \isavar{sS}\ \isavar{sMem}\ \isavar{sAll}\ \isavar{W}\ \isavar{ent}\ \isavar{sPow}\ {\isasymequiv}\ {\isacharparenleft}{\kern0pt}{\isacharparenleft}{\kern0pt}{\isasymforall}\isabound{g}\ \isabound{a}{\isachardot}{\kern0pt}\ \isabound{g}\ {\isasymdownharpoonleft}\ \isavar{sPow}\ \isabound{a}\ {\isacharequal}{\kern0pt}\ \isavar{sPow}\ {\isacharparenleft}{\kern0pt}\isabound{g}\ {\isasymdownharpoonleft}\ \isabound{a}{\isacharparenright}{\kern0pt}{\isacharparenright}{\kern0pt}\ {\isasymand}\ {\isacharparenleft}{\kern0pt}{\isasymforall}\isabound{a}{\isachardot}{\kern0pt}\ \isavar{W}\ {\isacharparenleft}{\kern0pt}\isavar{sPow}\ \isabound{a}{\isacharparenright}{\kern0pt}\ {\isacharequal}{\kern0pt}\ \isavar{W}\ \isabound{a}{\isacharparenright}{\kern0pt}{\isacharparenright}{\kern0pt}\ {\isasymand}\ {\isacharparenleft}{\kern0pt}{\isasymforall}\isabound{{\isasymGamma}}\ \isabound{a}{\isachardot}{\kern0pt}\ \isavar{ent}\ \isabound{{\isasymGamma}}\ {\isacharparenleft}{\kern0pt}\isavar{sS}\ \isabound{a}{\isacharparenright}{\kern0pt}\ {\isasymlongrightarrow}\ \isavar{ent}\ \isabound{{\isasymGamma}}\ {\isacharparenleft}{\kern0pt}\isavar{sS}\ {\isacharparenleft}{\kern0pt}\isavar{sPow}\ \isabound{a}{\isacharparenright}{\kern0pt}{\isacharparenright}{\kern0pt}{\isacharparenright}{\kern0pt}\ {\isasymand}\ {\isacharparenleft}{\kern0pt}{\isasymforall}\isabound{{\isasymGamma}}\ \isabound{x}\ \isabound{a}{\isachardot}{\kern0pt}\ \isavar{ent}\ \isabound{{\isasymGamma}}\ {\isacharparenleft}{\kern0pt}\isavar{sMem}\ \isabound{x}\ {\isacharparenleft}{\kern0pt}\isavar{sPow}\ \isabound{a}{\isacharparenright}{\kern0pt}{\isacharparenright}{\kern0pt}\ {\isasymlongrightarrow}\ \isavar{ent}\ \isabound{{\isasymGamma}}\ {\isacharparenleft}{\kern0pt}\isavar{sS}\ \isabound{a}{\isacharparenright}{\kern0pt}\ {\isasymlongrightarrow}\ \isavar{ent}\ \isabound{{\isasymGamma}}\ {\isacharparenleft}{\kern0pt}\isaconst{gset{\isacharunderscore}{\kern0pt}ops{\isachardot}{\kern0pt}sSub}\ \isavar{sMem}\ \isavar{sAll}\ \isabound{x}\ \isabound{a}{\isacharparenright}{\kern0pt}{\isacharparenright}{\kern0pt}\ {\isasymand}\ {\isacharparenleft}{\kern0pt}{\isasymforall}\isabound{{\isasymGamma}}\ \isabound{x}\ \isabound{a}{\isachardot}{\kern0pt}\ \isavar{ent}\ \isabound{{\isasymGamma}}\ {\isacharparenleft}{\kern0pt}\isavar{sS}\ \isabound{x}{\isacharparenright}{\kern0pt}\ {\isasymlongrightarrow}\ \isavar{ent}\ \isabound{{\isasymGamma}}\ {\isacharparenleft}{\kern0pt}\isaconst{gset{\isacharunderscore}{\kern0pt}ops{\isachardot}{\kern0pt}sSub}\ \isavar{sMem}\ \isavar{sAll}\ \isabound{x}\ \isabound{a}{\isacharparenright}{\kern0pt}\ {\isasymlongrightarrow}\ \isavar{ent}\ \isabound{{\isasymGamma}}\ {\isacharparenleft}{\kern0pt}\isavar{sS}\ \isabound{a}{\isacharparenright}{\kern0pt}\ {\isasymlongrightarrow}\ \isavar{ent}\ \isabound{{\isasymGamma}}\ {\isacharparenleft}{\kern0pt}\isavar{sMem}\ \isabound{x}\ {\isacharparenleft}{\kern0pt}\isavar{sPow}\ \isabound{a}{\isacharparenright}{\kern0pt}{\isacharparenright}{\kern0pt}{\isacharparenright}{\kern0pt}}%
}%
\SNIP{Hybrids-Paper-Statements:thm:gset-pow-def-0}{%
\isakeywordONE{thm}\isamarkupfalse%
\ gset{\isacharunderscore}{\kern0pt}pow{\isacharunderscore}{\kern0pt}def%
\isanewline%
}%
\SNIP{Hybrids-Paper-Statements:thm:gset-pow-def-1}{%
\isa{\isaconst{gset{\isacharunderscore}{\kern0pt}pow}\ \isavar{sS}\ \isavar{sEq}\ \isavar{sMem}\ \isavar{sAll}\ \isavar{ent}\ \isavar{sPow}\ {\isasymequiv}\ \isaconst{gset}\ \isavar{sS}\ \isavar{sEq}\ \isavar{sMem}\ \isavar{sAll}\ \isavar{ent}\ {\isasymand}\ \isaconst{gset{\isacharunderscore}{\kern0pt}pow{\isacharunderscore}{\kern0pt}axioms}\ \isavar{sS}\ \isavar{sMem}\ \isavar{sAll}\ \isavar{ent}\ \isavar{sPow}}%
}%
\SNIP{Hybrids-Paper-Statements:thm:gset-pow-axioms-def-0}{%
\isakeywordONE{thm}\isamarkupfalse%
\ gset{\isacharunderscore}{\kern0pt}pow{\isacharunderscore}{\kern0pt}axioms{\isacharunderscore}{\kern0pt}def%
\isanewline%
}%
\SNIP{Hybrids-Paper-Statements:thm:gset-pow-axioms-def-1}{%
\isa{\isaconst{gset{\isacharunderscore}{\kern0pt}pow{\isacharunderscore}{\kern0pt}axioms}\ \isavar{sS}\ \isavar{sMem}\ \isavar{sAll}\ \isavar{ent}\ \isavar{sPow}\ {\isasymequiv}\ {\isacharparenleft}{\kern0pt}{\isacharparenleft}{\kern0pt}{\isasymforall}\isabound{g}\ \isabound{a}{\isachardot}{\kern0pt}\ \isabound{g}\ {\isasymdownharpoonleft}\ \isavar{sPow}\ \isabound{a}\ {\isacharequal}{\kern0pt}\ \isavar{sPow}\ {\isacharparenleft}{\kern0pt}\isabound{g}\ {\isasymdownharpoonleft}\ \isabound{a}{\isacharparenright}{\kern0pt}{\isacharparenright}{\kern0pt}\ {\isasymand}\ {\isacharparenleft}{\kern0pt}{\isasymforall}\isabound{a}{\isachardot}{\kern0pt}\ \isaconst{rga{\isachardot}{\kern0pt}wft}\ {\isacharparenleft}{\kern0pt}\isavar{sPow}\ \isabound{a}{\isacharparenright}{\kern0pt}\ {\isacharequal}{\kern0pt}\ \isaconst{rga{\isachardot}{\kern0pt}wft}\ \isabound{a}{\isacharparenright}{\kern0pt}{\isacharparenright}{\kern0pt}\ {\isasymand}\ {\isacharparenleft}{\kern0pt}{\isasymforall}\isabound{{\isasymGamma}}\ \isabound{a}{\isachardot}{\kern0pt}\ \isavar{ent}\ \isabound{{\isasymGamma}}\ {\isacharparenleft}{\kern0pt}\isavar{sS}\ \isabound{a}{\isacharparenright}{\kern0pt}\ {\isasymlongrightarrow}\ \isavar{ent}\ \isabound{{\isasymGamma}}\ {\isacharparenleft}{\kern0pt}\isavar{sS}\ {\isacharparenleft}{\kern0pt}\isavar{sPow}\ \isabound{a}{\isacharparenright}{\kern0pt}{\isacharparenright}{\kern0pt}{\isacharparenright}{\kern0pt}\ {\isasymand}\ {\isacharparenleft}{\kern0pt}{\isasymforall}\isabound{{\isasymGamma}}\ \isabound{x}\ \isabound{a}{\isachardot}{\kern0pt}\ \isavar{ent}\ \isabound{{\isasymGamma}}\ {\isacharparenleft}{\kern0pt}\isavar{sMem}\ \isabound{x}\ {\isacharparenleft}{\kern0pt}\isavar{sPow}\ \isabound{a}{\isacharparenright}{\kern0pt}{\isacharparenright}{\kern0pt}\ {\isasymlongrightarrow}\ \isavar{ent}\ \isabound{{\isasymGamma}}\ {\isacharparenleft}{\kern0pt}\isavar{sS}\ \isabound{a}{\isacharparenright}{\kern0pt}\ {\isasymlongrightarrow}\ \isavar{ent}\ \isabound{{\isasymGamma}}\ {\isacharparenleft}{\kern0pt}\isaconst{gset{\isacharunderscore}{\kern0pt}ops{\isachardot}{\kern0pt}sSub}\ \isavar{sMem}\ \isavar{sAll}\ \isabound{x}\ \isabound{a}{\isacharparenright}{\kern0pt}{\isacharparenright}{\kern0pt}\ {\isasymand}\ {\isacharparenleft}{\kern0pt}{\isasymforall}\isabound{{\isasymGamma}}\ \isabound{x}\ \isabound{a}{\isachardot}{\kern0pt}\ \isavar{ent}\ \isabound{{\isasymGamma}}\ {\isacharparenleft}{\kern0pt}\isavar{sS}\ \isabound{x}{\isacharparenright}{\kern0pt}\ {\isasymlongrightarrow}\ \isavar{ent}\ \isabound{{\isasymGamma}}\ {\isacharparenleft}{\kern0pt}\isaconst{gset{\isacharunderscore}{\kern0pt}ops{\isachardot}{\kern0pt}sSub}\ \isavar{sMem}\ \isavar{sAll}\ \isabound{x}\ \isabound{a}{\isacharparenright}{\kern0pt}\ {\isasymlongrightarrow}\ \isavar{ent}\ \isabound{{\isasymGamma}}\ {\isacharparenleft}{\kern0pt}\isavar{sS}\ \isabound{a}{\isacharparenright}{\kern0pt}\ {\isasymlongrightarrow}\ \isavar{ent}\ \isabound{{\isasymGamma}}\ {\isacharparenleft}{\kern0pt}\isavar{sMem}\ \isabound{x}\ {\isacharparenleft}{\kern0pt}\isavar{sPow}\ \isabound{a}{\isacharparenright}{\kern0pt}{\isacharparenright}{\kern0pt}{\isacharparenright}{\kern0pt}}%
}%
\SNIP{Hybrids-Paper-Statements:thm:gsetW-rep-def-0}{%
\isakeywordONE{thm}\isamarkupfalse%
\ gsetW{\isacharunderscore}{\kern0pt}rep{\isacharunderscore}{\kern0pt}def%
\isanewline%
}%
\SNIP{Hybrids-Paper-Statements:thm:gsetW-rep-def-1}{%
\isa{\isaconst{gsetW{\isacharunderscore}{\kern0pt}rep}\ \isavar{sS}\ \isavar{sEq}\ \isavar{sMem}\ \isavar{sAll}\ \isavar{W}\ \isavar{HS}\ \isavar{ent}\ \isavar{sRep}\ {\isasymequiv}\ \isaconst{gsetW}\ \isavar{sS}\ \isavar{sEq}\ \isavar{sMem}\ \isavar{sAll}\ \isavar{W}\ \isavar{HS}\ \isavar{ent}\ {\isasymand}\ \isaconst{gsetW{\isacharunderscore}{\kern0pt}rep{\isacharunderscore}{\kern0pt}axioms}\ \isavar{sS}\ \isavar{sEq}\ \isavar{sMem}\ \isavar{sAll}\ \isavar{W}\ \isavar{ent}\ \isavar{sRep}}%
}%
\SNIP{Hybrids-Paper-Statements:thm:gsetW-rep-axioms-def-0}{%
\isakeywordONE{thm}\isamarkupfalse%
\ gsetW{\isacharunderscore}{\kern0pt}rep{\isacharunderscore}{\kern0pt}axioms{\isacharunderscore}{\kern0pt}def%
\isanewline%
}%
\SNIP{Hybrids-Paper-Statements:thm:gsetW-rep-axioms-def-1}{%
\isa{\isaconst{gsetW{\isacharunderscore}{\kern0pt}rep{\isacharunderscore}{\kern0pt}axioms}\ \isavar{sS}\ \isavar{sEq}\ \isavar{sMem}\ \isavar{sAll}\ \isavar{W}\ \isavar{ent}\ \isavar{sRep}\ {\isasymequiv}\ {\isacharparenleft}{\kern0pt}{\isacharparenleft}{\kern0pt}{\isasymforall}\isabound{g}\ \isabound{a}\ \isabound{f}{\isachardot}{\kern0pt}\ \isabound{g}\ {\isasymdownharpoonleft}\ \isavar{sRep}\ \isabound{a}\ \isabound{f}\ {\isacharequal}{\kern0pt}\ \isavar{sRep}\ {\isacharparenleft}{\kern0pt}\isabound{g}\ {\isasymdownharpoonleft}\ \isabound{a}{\isacharparenright}{\kern0pt}\ {\isacharparenleft}{\kern0pt}\isabound{g}\ {\isasymdownharpoonleft}\ \isabound{f}{\isacharparenright}{\kern0pt}{\isacharparenright}{\kern0pt}\ {\isasymand}\ {\isacharparenleft}{\kern0pt}{\isasymforall}\isabound{a}\ \isabound{f}{\isachardot}{\kern0pt}\ \isavar{W}\ {\isacharparenleft}{\kern0pt}\isavar{sRep}\ \isabound{a}\ \isabound{f}{\isacharparenright}{\kern0pt}\ {\isacharequal}{\kern0pt}\ {\isacharparenleft}{\kern0pt}\isavar{W}\ \isabound{a}\ {\isasymand}\ \isavar{W}\ \isabound{f}{\isacharparenright}{\kern0pt}{\isacharparenright}{\kern0pt}{\isacharparenright}{\kern0pt}\ {\isasymand}\ {\isacharparenleft}{\kern0pt}{\isasymforall}\isabound{{\isasymGamma}}\ \isabound{a}\ \isabound{f}{\isachardot}{\kern0pt}\ \isavar{ent}\ \isabound{{\isasymGamma}}\ {\isacharparenleft}{\kern0pt}\isavar{sS}\ \isabound{a}{\isacharparenright}{\kern0pt}\ {\isasymlongrightarrow}\ \isavar{ent}\ \isabound{{\isasymGamma}}\ {\isacharparenleft}{\kern0pt}\isaconst{gset{\isacharunderscore}{\kern0pt}ops{\isachardot}{\kern0pt}sBall}\ \isavar{sMem}\ \isavar{sAll}\ \isabound{a}\ {\isacharparenleft}{\kern0pt}\isactrlbold {\isasymlambda}\isavar{sS}\ {\isacharparenleft}{\kern0pt}\isaconst{rga{\isachardot}{\kern0pt}trmApp}\ {\isacharparenleft}{\kern0pt}{\isasymupharpoonleft}\isabound{f}{\isacharparenright}{\kern0pt}\ \isactrlbold v\isactrlsub {\isadigit{0}}{\isacharparenright}{\kern0pt}{\isacharparenright}{\kern0pt}{\isacharparenright}{\kern0pt}\ {\isasymlongrightarrow}\ \isavar{ent}\ \isabound{{\isasymGamma}}\ {\isacharparenleft}{\kern0pt}\isavar{sS}\ {\isacharparenleft}{\kern0pt}\isavar{sRep}\ \isabound{a}\ \isabound{f}{\isacharparenright}{\kern0pt}{\isacharparenright}{\kern0pt}{\isacharparenright}{\kern0pt}\ {\isasymand}\ {\isacharparenleft}{\kern0pt}{\isasymforall}\isabound{{\isasymGamma}}\ \isabound{a}\ \isabound{f}\ \isabound{y}{\isachardot}{\kern0pt}\ \isavar{ent}\ \isabound{{\isasymGamma}}\ {\isacharparenleft}{\kern0pt}\isavar{sS}\ \isabound{a}{\isacharparenright}{\kern0pt}\ {\isasymlongrightarrow}\ \isavar{ent}\ \isabound{{\isasymGamma}}\ {\isacharparenleft}{\kern0pt}\isaconst{gset{\isacharunderscore}{\kern0pt}ops{\isachardot}{\kern0pt}sBall}\ \isavar{sMem}\ \isavar{sAll}\ \isabound{a}\ {\isacharparenleft}{\kern0pt}\isactrlbold {\isasymlambda}\isavar{sS}\ {\isacharparenleft}{\kern0pt}\isaconst{rga{\isachardot}{\kern0pt}trmApp}\ {\isacharparenleft}{\kern0pt}{\isasymupharpoonleft}\isabound{f}{\isacharparenright}{\kern0pt}\ \isactrlbold v\isactrlsub {\isadigit{0}}{\isacharparenright}{\kern0pt}{\isacharparenright}{\kern0pt}{\isacharparenright}{\kern0pt}\ {\isasymlongrightarrow}\ \isavar{ent}\ \isabound{{\isasymGamma}}\ {\isacharparenleft}{\kern0pt}\isavar{sMem}\ \isabound{y}\ {\isacharparenleft}{\kern0pt}\isavar{sRep}\ \isabound{a}\ \isabound{f}{\isacharparenright}{\kern0pt}{\isacharparenright}{\kern0pt}\ {\isasymlongrightarrow}\ \isavar{ent}\ \isabound{{\isasymGamma}}\ {\isacharparenleft}{\kern0pt}\isaconst{gset{\isacharunderscore}{\kern0pt}ops{\isachardot}{\kern0pt}sBex}\ \isavar{sMem}\ \isavar{sAll}\ \isabound{a}\ {\isacharparenleft}{\kern0pt}\isactrlbold {\isasymlambda}\isavar{sEq}\ {\isacharparenleft}{\kern0pt}{\isasymupharpoonleft}\isabound{y}{\isacharparenright}{\kern0pt}\ {\isacharparenleft}{\kern0pt}\isaconst{rga{\isachardot}{\kern0pt}trmApp}\ {\isacharparenleft}{\kern0pt}{\isasymupharpoonleft}\isabound{f}{\isacharparenright}{\kern0pt}\ \isactrlbold v\isactrlsub {\isadigit{0}}{\isacharparenright}{\kern0pt}{\isacharparenright}{\kern0pt}{\isacharparenright}{\kern0pt}{\isacharparenright}{\kern0pt}\ {\isasymand}\ {\isacharparenleft}{\kern0pt}{\isasymforall}\isabound{{\isasymGamma}}\ \isabound{a}\ \isabound{f}\ \isabound{x}{\isachardot}{\kern0pt}\ \isavar{ent}\ \isabound{{\isasymGamma}}\ {\isacharparenleft}{\kern0pt}\isavar{sS}\ \isabound{a}{\isacharparenright}{\kern0pt}\ {\isasymlongrightarrow}\ \isavar{ent}\ \isabound{{\isasymGamma}}\ {\isacharparenleft}{\kern0pt}\isaconst{gset{\isacharunderscore}{\kern0pt}ops{\isachardot}{\kern0pt}sBall}\ \isavar{sMem}\ \isavar{sAll}\ \isabound{a}\ {\isacharparenleft}{\kern0pt}\isactrlbold {\isasymlambda}\isavar{sS}\ {\isacharparenleft}{\kern0pt}\isaconst{rga{\isachardot}{\kern0pt}trmApp}\ {\isacharparenleft}{\kern0pt}{\isasymupharpoonleft}\isabound{f}{\isacharparenright}{\kern0pt}\ \isactrlbold v\isactrlsub {\isadigit{0}}{\isacharparenright}{\kern0pt}{\isacharparenright}{\kern0pt}{\isacharparenright}{\kern0pt}\ {\isasymlongrightarrow}\ \isavar{ent}\ \isabound{{\isasymGamma}}\ {\isacharparenleft}{\kern0pt}\isavar{sMem}\ \isabound{x}\ \isabound{a}{\isacharparenright}{\kern0pt}\ {\isasymlongrightarrow}\ \isavar{ent}\ \isabound{{\isasymGamma}}\ {\isacharparenleft}{\kern0pt}\isavar{sMem}\ {\isacharparenleft}{\kern0pt}\isaconst{rga{\isachardot}{\kern0pt}trmApp}\ \isabound{f}\ \isabound{x}{\isacharparenright}{\kern0pt}\ {\isacharparenleft}{\kern0pt}\isavar{sRep}\ \isabound{a}\ \isabound{f}{\isacharparenright}{\kern0pt}{\isacharparenright}{\kern0pt}{\isacharparenright}{\kern0pt}}%
}%
\SNIP{Hybrids-Paper-Statements:thm:gset-rep-def-0}{%
\isakeywordONE{thm}\isamarkupfalse%
\ gset{\isacharunderscore}{\kern0pt}rep{\isacharunderscore}{\kern0pt}def%
\isanewline%
}%
\SNIP{Hybrids-Paper-Statements:thm:gset-rep-def-1}{%
\isa{\isaconst{gset{\isacharunderscore}{\kern0pt}rep}\ \isavar{sS}\ \isavar{sEq}\ \isavar{sMem}\ \isavar{sAll}\ \isavar{ent}\ \isavar{sRep}\ {\isasymequiv}\ \isaconst{gset}\ \isavar{sS}\ \isavar{sEq}\ \isavar{sMem}\ \isavar{sAll}\ \isavar{ent}\ {\isasymand}\ \isaconst{gset{\isacharunderscore}{\kern0pt}rep{\isacharunderscore}{\kern0pt}axioms}\ \isavar{sS}\ \isavar{sEq}\ \isavar{sMem}\ \isavar{sAll}\ \isavar{ent}\ \isavar{sRep}}%
}%
\SNIP{Hybrids-Paper-Statements:thm:gset-rep-axioms-def-0}{%
\isakeywordONE{thm}\isamarkupfalse%
\ gset{\isacharunderscore}{\kern0pt}rep{\isacharunderscore}{\kern0pt}axioms{\isacharunderscore}{\kern0pt}def%
\isanewline%
}%
\SNIP{Hybrids-Paper-Statements:thm:gset-rep-axioms-def-1}{%
\isa{\isaconst{gset{\isacharunderscore}{\kern0pt}rep{\isacharunderscore}{\kern0pt}axioms}\ \isavar{sS}\ \isavar{sEq}\ \isavar{sMem}\ \isavar{sAll}\ \isavar{ent}\ \isavar{sRep}\ {\isasymequiv}\ {\isacharparenleft}{\kern0pt}{\isacharparenleft}{\kern0pt}{\isasymforall}\isabound{g}\ \isabound{a}\ \isabound{f}{\isachardot}{\kern0pt}\ \isabound{g}\ {\isasymdownharpoonleft}\ \isavar{sRep}\ \isabound{a}\ \isabound{f}\ {\isacharequal}{\kern0pt}\ \isavar{sRep}\ {\isacharparenleft}{\kern0pt}\isabound{g}\ {\isasymdownharpoonleft}\ \isabound{a}{\isacharparenright}{\kern0pt}\ {\isacharparenleft}{\kern0pt}\isabound{g}\ {\isasymdownharpoonleft}\ \isabound{f}{\isacharparenright}{\kern0pt}{\isacharparenright}{\kern0pt}\ {\isasymand}\ {\isacharparenleft}{\kern0pt}{\isasymforall}\isabound{a}\ \isabound{f}{\isachardot}{\kern0pt}\ \isaconst{rga{\isachardot}{\kern0pt}wft}\ {\isacharparenleft}{\kern0pt}\isavar{sRep}\ \isabound{a}\ \isabound{f}{\isacharparenright}{\kern0pt}\ {\isacharequal}{\kern0pt}\ {\isacharparenleft}{\kern0pt}\isaconst{rga{\isachardot}{\kern0pt}wft}\ \isabound{a}\ {\isasymand}\ \isaconst{rga{\isachardot}{\kern0pt}wft}\ \isabound{f}{\isacharparenright}{\kern0pt}{\isacharparenright}{\kern0pt}{\isacharparenright}{\kern0pt}\ {\isasymand}\ {\isacharparenleft}{\kern0pt}{\isasymforall}\isabound{{\isasymGamma}}\ \isabound{a}\ \isabound{f}{\isachardot}{\kern0pt}\ \isavar{ent}\ \isabound{{\isasymGamma}}\ {\isacharparenleft}{\kern0pt}\isavar{sS}\ \isabound{a}{\isacharparenright}{\kern0pt}\ {\isasymlongrightarrow}\ \isavar{ent}\ \isabound{{\isasymGamma}}\ {\isacharparenleft}{\kern0pt}\isaconst{gset{\isacharunderscore}{\kern0pt}ops{\isachardot}{\kern0pt}sBall}\ \isavar{sMem}\ \isavar{sAll}\ \isabound{a}\ {\isacharparenleft}{\kern0pt}\isactrlbold {\isasymlambda}\isavar{sS}\ {\isacharparenleft}{\kern0pt}\isaconst{rga{\isachardot}{\kern0pt}trmApp}\ {\isacharparenleft}{\kern0pt}{\isasymupharpoonleft}\isabound{f}{\isacharparenright}{\kern0pt}\ \isactrlbold v\isactrlsub {\isadigit{0}}{\isacharparenright}{\kern0pt}{\isacharparenright}{\kern0pt}{\isacharparenright}{\kern0pt}\ {\isasymlongrightarrow}\ \isavar{ent}\ \isabound{{\isasymGamma}}\ {\isacharparenleft}{\kern0pt}\isavar{sS}\ {\isacharparenleft}{\kern0pt}\isavar{sRep}\ \isabound{a}\ \isabound{f}{\isacharparenright}{\kern0pt}{\isacharparenright}{\kern0pt}{\isacharparenright}{\kern0pt}\ {\isasymand}\ {\isacharparenleft}{\kern0pt}{\isasymforall}\isabound{{\isasymGamma}}\ \isabound{a}\ \isabound{f}\ \isabound{y}{\isachardot}{\kern0pt}\ \isavar{ent}\ \isabound{{\isasymGamma}}\ {\isacharparenleft}{\kern0pt}\isavar{sS}\ \isabound{a}{\isacharparenright}{\kern0pt}\ {\isasymlongrightarrow}\ \isavar{ent}\ \isabound{{\isasymGamma}}\ {\isacharparenleft}{\kern0pt}\isaconst{gset{\isacharunderscore}{\kern0pt}ops{\isachardot}{\kern0pt}sBall}\ \isavar{sMem}\ \isavar{sAll}\ \isabound{a}\ {\isacharparenleft}{\kern0pt}\isactrlbold {\isasymlambda}\isavar{sS}\ {\isacharparenleft}{\kern0pt}\isaconst{rga{\isachardot}{\kern0pt}trmApp}\ {\isacharparenleft}{\kern0pt}{\isasymupharpoonleft}\isabound{f}{\isacharparenright}{\kern0pt}\ \isactrlbold v\isactrlsub {\isadigit{0}}{\isacharparenright}{\kern0pt}{\isacharparenright}{\kern0pt}{\isacharparenright}{\kern0pt}\ {\isasymlongrightarrow}\ \isavar{ent}\ \isabound{{\isasymGamma}}\ {\isacharparenleft}{\kern0pt}\isavar{sMem}\ \isabound{y}\ {\isacharparenleft}{\kern0pt}\isavar{sRep}\ \isabound{a}\ \isabound{f}{\isacharparenright}{\kern0pt}{\isacharparenright}{\kern0pt}\ {\isasymlongrightarrow}\ \isavar{ent}\ \isabound{{\isasymGamma}}\ {\isacharparenleft}{\kern0pt}\isaconst{gset{\isacharunderscore}{\kern0pt}ops{\isachardot}{\kern0pt}sBex}\ \isavar{sMem}\ \isavar{sAll}\ \isabound{a}\ {\isacharparenleft}{\kern0pt}\isactrlbold {\isasymlambda}\isavar{sEq}\ {\isacharparenleft}{\kern0pt}{\isasymupharpoonleft}\isabound{y}{\isacharparenright}{\kern0pt}\ {\isacharparenleft}{\kern0pt}\isaconst{rga{\isachardot}{\kern0pt}trmApp}\ {\isacharparenleft}{\kern0pt}{\isasymupharpoonleft}\isabound{f}{\isacharparenright}{\kern0pt}\ \isactrlbold v\isactrlsub {\isadigit{0}}{\isacharparenright}{\kern0pt}{\isacharparenright}{\kern0pt}{\isacharparenright}{\kern0pt}{\isacharparenright}{\kern0pt}\ {\isasymand}\ {\isacharparenleft}{\kern0pt}{\isasymforall}\isabound{{\isasymGamma}}\ \isabound{a}\ \isabound{f}\ \isabound{x}{\isachardot}{\kern0pt}\ \isavar{ent}\ \isabound{{\isasymGamma}}\ {\isacharparenleft}{\kern0pt}\isavar{sS}\ \isabound{a}{\isacharparenright}{\kern0pt}\ {\isasymlongrightarrow}\ \isavar{ent}\ \isabound{{\isasymGamma}}\ {\isacharparenleft}{\kern0pt}\isaconst{gset{\isacharunderscore}{\kern0pt}ops{\isachardot}{\kern0pt}sBall}\ \isavar{sMem}\ \isavar{sAll}\ \isabound{a}\ {\isacharparenleft}{\kern0pt}\isactrlbold {\isasymlambda}\isavar{sS}\ {\isacharparenleft}{\kern0pt}\isaconst{rga{\isachardot}{\kern0pt}trmApp}\ {\isacharparenleft}{\kern0pt}{\isasymupharpoonleft}\isabound{f}{\isacharparenright}{\kern0pt}\ \isactrlbold v\isactrlsub {\isadigit{0}}{\isacharparenright}{\kern0pt}{\isacharparenright}{\kern0pt}{\isacharparenright}{\kern0pt}\ {\isasymlongrightarrow}\ \isavar{ent}\ \isabound{{\isasymGamma}}\ {\isacharparenleft}{\kern0pt}\isavar{sMem}\ \isabound{x}\ \isabound{a}{\isacharparenright}{\kern0pt}\ {\isasymlongrightarrow}\ \isavar{ent}\ \isabound{{\isasymGamma}}\ {\isacharparenleft}{\kern0pt}\isavar{sMem}\ {\isacharparenleft}{\kern0pt}\isaconst{rga{\isachardot}{\kern0pt}trmApp}\ \isabound{f}\ \isabound{x}{\isacharparenright}{\kern0pt}\ {\isacharparenleft}{\kern0pt}\isavar{sRep}\ \isabound{a}\ \isabound{f}{\isacharparenright}{\kern0pt}{\isacharparenright}{\kern0pt}{\isacharparenright}{\kern0pt}}%
}%
\SNIP{Hybrids-Paper-Statements:thm:gsetW-sati-def-0}{%
\isakeywordONE{thm}\isamarkupfalse%
\ gsetW{\isacharunderscore}{\kern0pt}sati{\isacharunderscore}{\kern0pt}def%
\isanewline%
}%
\SNIP{Hybrids-Paper-Statements:thm:gsetW-sati-def-1}{%
\isa{\isaconst{gsetW{\isacharunderscore}{\kern0pt}sati}\ \isavar{sS}\ \isavar{sEq}\ \isavar{sMem}\ \isavar{sAll}\ \isavar{W}\ \isavar{HS}\ \isavar{ent}\ {\isasymequiv}\ \isaconst{gsetW}\ \isavar{sS}\ \isavar{sEq}\ \isavar{sMem}\ \isavar{sAll}\ \isavar{W}\ \isavar{HS}\ \isavar{ent}\ {\isasymand}\ \isaconst{gsetW{\isacharunderscore}{\kern0pt}sati{\isacharunderscore}{\kern0pt}axioms}\ \isavar{sAll}\ \isavar{ent}}%
}%
\SNIP{Hybrids-Paper-Statements:thm:gsetW-sati-axioms-def-0}{%
\isakeywordONE{thm}\isamarkupfalse%
\ gsetW{\isacharunderscore}{\kern0pt}sati{\isacharunderscore}{\kern0pt}axioms{\isacharunderscore}{\kern0pt}def%
\isanewline%
}%
\SNIP{Hybrids-Paper-Statements:thm:gsetW-sati-axioms-def-1}{%
\isa{\isaconst{gsetW{\isacharunderscore}{\kern0pt}sati{\isacharunderscore}{\kern0pt}axioms}\ \isavar{sAll}\ \isavar{ent}\ {\isasymequiv}\ {\isasymforall}\isabound{{\isasymGamma}}\ \isabound{f}{\isachardot}{\kern0pt}\ \isavar{ent}\ \isabound{{\isasymGamma}}\ {\isacharparenleft}{\kern0pt}\isavar{sAll}\ {\isacharparenleft}{\kern0pt}\isactrlbold {\isasymlambda}\isaconst{rga{\isachardot}{\kern0pt}trmTypeBool}\ {\isacharparenleft}{\kern0pt}\isaconst{rga{\isachardot}{\kern0pt}trmApp}\ {\isacharparenleft}{\kern0pt}{\isasymupharpoonleft}\isabound{f}{\isacharparenright}{\kern0pt}\ \isactrlbold v\isactrlsub {\isadigit{0}}{\isacharparenright}{\kern0pt}{\isacharparenright}{\kern0pt}{\isacharparenright}{\kern0pt}\ {\isasymlongrightarrow}\ \isavar{ent}\ \isabound{{\isasymGamma}}\ {\isacharparenleft}{\kern0pt}\isaconst{rga{\isachardot}{\kern0pt}trmTypeBool}\ {\isacharparenleft}{\kern0pt}\isavar{sAll}\ \isabound{f}{\isacharparenright}{\kern0pt}{\isacharparenright}{\kern0pt}}%
}%
\SNIP{Hybrids-Paper-Statements:thm:gset-sati-def-0}{%
\isakeywordONE{thm}\isamarkupfalse%
\ gset{\isacharunderscore}{\kern0pt}sati{\isacharunderscore}{\kern0pt}def%
\isanewline%
}%
\SNIP{Hybrids-Paper-Statements:thm:gset-sati-def-1}{%
\isa{\isaconst{gset{\isacharunderscore}{\kern0pt}sati}\ \isavar{sS}\ \isavar{sEq}\ \isavar{sMem}\ \isavar{sAll}\ \isavar{ent}\ {\isasymequiv}\ \isaconst{gset}\ \isavar{sS}\ \isavar{sEq}\ \isavar{sMem}\ \isavar{sAll}\ \isavar{ent}\ {\isasymand}\ \isaconst{gset{\isacharunderscore}{\kern0pt}sati{\isacharunderscore}{\kern0pt}axioms}\ \isavar{sAll}\ \isavar{ent}}%
}%
\SNIP{Hybrids-Paper-Statements:thm:gset-sati-axioms-def-0}{%
\isakeywordONE{thm}\isamarkupfalse%
\ gset{\isacharunderscore}{\kern0pt}sati{\isacharunderscore}{\kern0pt}axioms{\isacharunderscore}{\kern0pt}def%
\isanewline%
}%
\SNIP{Hybrids-Paper-Statements:thm:gset-sati-axioms-def-1}{%
\isa{\isaconst{gset{\isacharunderscore}{\kern0pt}sati{\isacharunderscore}{\kern0pt}axioms}\ \isavar{sAll}\ \isavar{ent}\ {\isasymequiv}\ {\isasymforall}\isabound{{\isasymGamma}}\ \isabound{f}{\isachardot}{\kern0pt}\ \isavar{ent}\ \isabound{{\isasymGamma}}\ {\isacharparenleft}{\kern0pt}\isavar{sAll}\ {\isacharparenleft}{\kern0pt}\isactrlbold {\isasymlambda}\isaconst{rga{\isachardot}{\kern0pt}trmTypeBool}\ {\isacharparenleft}{\kern0pt}\isaconst{rga{\isachardot}{\kern0pt}trmApp}\ {\isacharparenleft}{\kern0pt}{\isasymupharpoonleft}\isabound{f}{\isacharparenright}{\kern0pt}\ \isactrlbold v\isactrlsub {\isadigit{0}}{\isacharparenright}{\kern0pt}{\isacharparenright}{\kern0pt}{\isacharparenright}{\kern0pt}\ {\isasymlongrightarrow}\ \isavar{ent}\ \isabound{{\isasymGamma}}\ {\isacharparenleft}{\kern0pt}\isaconst{rga{\isachardot}{\kern0pt}trmTypeBool}\ {\isacharparenleft}{\kern0pt}\isavar{sAll}\ \isabound{f}{\isacharparenright}{\kern0pt}{\isacharparenright}{\kern0pt}}%
}%
\SNIP{Hybrids-Paper-Statements:thm:gset-sep-def-0}{%
\isakeywordONE{thm}\isamarkupfalse%
\ gset{\isacharunderscore}{\kern0pt}sep{\isacharunderscore}{\kern0pt}def%
\isanewline%
}%
\SNIP{Hybrids-Paper-Statements:thm:gset-sep-def-1}{%
\isa{\isaconst{gset{\isacharunderscore}{\kern0pt}sep}\ \isavar{sS}\ \isavar{sEq}\ \isavar{sMem}\ \isavar{sAll}\ \isavar{ent}\ \isavar{sSep}\ {\isasymequiv}\ \isaconst{gset}\ \isavar{sS}\ \isavar{sEq}\ \isavar{sMem}\ \isavar{sAll}\ \isavar{ent}\ {\isasymand}\ \isaconst{gset{\isacharunderscore}{\kern0pt}sep{\isacharunderscore}{\kern0pt}axioms}\ \isavar{sS}\ \isavar{sMem}\ \isavar{sAll}\ \isavar{ent}\ \isavar{sSep}}%
}%
\SNIP{Hybrids-Paper-Statements:thm:gset-sep-axioms-def-0}{%
\isakeywordONE{thm}\isamarkupfalse%
\ gset{\isacharunderscore}{\kern0pt}sep{\isacharunderscore}{\kern0pt}axioms{\isacharunderscore}{\kern0pt}def%
\isanewline%
}%
\SNIP{Hybrids-Paper-Statements:thm:gset-sep-axioms-def-1}{%
\isa{\isaconst{gset{\isacharunderscore}{\kern0pt}sep{\isacharunderscore}{\kern0pt}axioms}\ \isavar{sS}\ \isavar{sMem}\ \isavar{sAll}\ \isavar{ent}\ \isavar{sSep}\ {\isasymequiv}\ {\isacharparenleft}{\kern0pt}{\isacharparenleft}{\kern0pt}{\isasymforall}\isabound{g}\ \isabound{a}\ \isabound{f}{\isachardot}{\kern0pt}\ \isabound{g}\ {\isasymdownharpoonleft}\ \isavar{sSep}\ \isabound{a}\ \isabound{f}\ {\isacharequal}{\kern0pt}\ \isavar{sSep}\ {\isacharparenleft}{\kern0pt}\isabound{g}\ {\isasymdownharpoonleft}\ \isabound{a}{\isacharparenright}{\kern0pt}\ {\isacharparenleft}{\kern0pt}\isabound{g}\ {\isasymdownharpoonleft}\ \isabound{f}{\isacharparenright}{\kern0pt}{\isacharparenright}{\kern0pt}\ {\isasymand}\ {\isacharparenleft}{\kern0pt}{\isasymforall}\isabound{a}\ \isabound{f}{\isachardot}{\kern0pt}\ \isaconst{rga{\isachardot}{\kern0pt}wft}\ {\isacharparenleft}{\kern0pt}\isavar{sSep}\ \isabound{a}\ \isabound{f}{\isacharparenright}{\kern0pt}\ {\isacharequal}{\kern0pt}\ {\isacharparenleft}{\kern0pt}\isaconst{rga{\isachardot}{\kern0pt}wft}\ \isabound{a}\ {\isasymand}\ \isaconst{rga{\isachardot}{\kern0pt}wft}\ \isabound{f}{\isacharparenright}{\kern0pt}{\isacharparenright}{\kern0pt}{\isacharparenright}{\kern0pt}\ {\isasymand}\ {\isacharparenleft}{\kern0pt}{\isasymforall}\isabound{{\isasymGamma}}\ \isabound{a}\ \isabound{f}{\isachardot}{\kern0pt}\ \isavar{ent}\ \isabound{{\isasymGamma}}\ {\isacharparenleft}{\kern0pt}\isavar{sS}\ \isabound{a}{\isacharparenright}{\kern0pt}\ {\isasymlongrightarrow}\ \isavar{ent}\ \isabound{{\isasymGamma}}\ {\isacharparenleft}{\kern0pt}\isaconst{gset{\isacharunderscore}{\kern0pt}ops{\isachardot}{\kern0pt}sBall}\ \isavar{sMem}\ \isavar{sAll}\ \isabound{a}\ {\isacharparenleft}{\kern0pt}\isactrlbold {\isasymlambda}\isaconst{rga{\isachardot}{\kern0pt}trmTypeBool}\ {\isacharparenleft}{\kern0pt}\isaconst{rga{\isachardot}{\kern0pt}trmApp}\ {\isacharparenleft}{\kern0pt}{\isasymupharpoonleft}\isabound{f}{\isacharparenright}{\kern0pt}\ \isactrlbold v\isactrlsub {\isadigit{0}}{\isacharparenright}{\kern0pt}{\isacharparenright}{\kern0pt}{\isacharparenright}{\kern0pt}\ {\isasymlongrightarrow}\ \isavar{ent}\ \isabound{{\isasymGamma}}\ {\isacharparenleft}{\kern0pt}\isavar{sS}\ {\isacharparenleft}{\kern0pt}\isavar{sSep}\ \isabound{a}\ \isabound{f}{\isacharparenright}{\kern0pt}{\isacharparenright}{\kern0pt}{\isacharparenright}{\kern0pt}\ {\isasymand}\ {\isacharparenleft}{\kern0pt}{\isasymforall}\isabound{{\isasymGamma}}\ \isabound{a}\ \isabound{f}\ \isabound{x}{\isachardot}{\kern0pt}\ \isavar{ent}\ \isabound{{\isasymGamma}}\ {\isacharparenleft}{\kern0pt}\isavar{sS}\ \isabound{a}{\isacharparenright}{\kern0pt}\ {\isasymlongrightarrow}\ \isavar{ent}\ \isabound{{\isasymGamma}}\ {\isacharparenleft}{\kern0pt}\isaconst{gset{\isacharunderscore}{\kern0pt}ops{\isachardot}{\kern0pt}sBall}\ \isavar{sMem}\ \isavar{sAll}\ \isabound{a}\ {\isacharparenleft}{\kern0pt}\isactrlbold {\isasymlambda}\isaconst{rga{\isachardot}{\kern0pt}trmTypeBool}\ {\isacharparenleft}{\kern0pt}\isaconst{rga{\isachardot}{\kern0pt}trmApp}\ {\isacharparenleft}{\kern0pt}{\isasymupharpoonleft}\isabound{f}{\isacharparenright}{\kern0pt}\ \isactrlbold v\isactrlsub {\isadigit{0}}{\isacharparenright}{\kern0pt}{\isacharparenright}{\kern0pt}{\isacharparenright}{\kern0pt}\ {\isasymlongrightarrow}\ \isavar{ent}\ \isabound{{\isasymGamma}}\ {\isacharparenleft}{\kern0pt}\isavar{sMem}\ \isabound{x}\ {\isacharparenleft}{\kern0pt}\isavar{sSep}\ \isabound{a}\ \isabound{f}{\isacharparenright}{\kern0pt}{\isacharparenright}{\kern0pt}\ {\isasymlongrightarrow}\ \isavar{ent}\ \isabound{{\isasymGamma}}\ {\isacharparenleft}{\kern0pt}\isaconst{rga{\isachardot}{\kern0pt}trmAnd}\ {\isacharparenleft}{\kern0pt}\isavar{sMem}\ \isabound{x}\ \isabound{a}{\isacharparenright}{\kern0pt}\ {\isacharparenleft}{\kern0pt}\isaconst{rga{\isachardot}{\kern0pt}trmApp}\ \isabound{f}\ \isabound{x}{\isacharparenright}{\kern0pt}{\isacharparenright}{\kern0pt}{\isacharparenright}{\kern0pt}\ {\isasymand}\ {\isacharparenleft}{\kern0pt}{\isasymforall}\isabound{{\isasymGamma}}\ \isabound{a}\ \isabound{f}\ \isabound{x}{\isachardot}{\kern0pt}\ \isavar{ent}\ \isabound{{\isasymGamma}}\ {\isacharparenleft}{\kern0pt}\isavar{sS}\ \isabound{a}{\isacharparenright}{\kern0pt}\ {\isasymlongrightarrow}\ \isavar{ent}\ \isabound{{\isasymGamma}}\ {\isacharparenleft}{\kern0pt}\isaconst{gset{\isacharunderscore}{\kern0pt}ops{\isachardot}{\kern0pt}sBall}\ \isavar{sMem}\ \isavar{sAll}\ \isabound{a}\ {\isacharparenleft}{\kern0pt}\isactrlbold {\isasymlambda}\isaconst{rga{\isachardot}{\kern0pt}trmTypeBool}\ {\isacharparenleft}{\kern0pt}\isaconst{rga{\isachardot}{\kern0pt}trmApp}\ {\isacharparenleft}{\kern0pt}{\isasymupharpoonleft}\isabound{f}{\isacharparenright}{\kern0pt}\ \isactrlbold v\isactrlsub {\isadigit{0}}{\isacharparenright}{\kern0pt}{\isacharparenright}{\kern0pt}{\isacharparenright}{\kern0pt}\ {\isasymlongrightarrow}\ \isavar{ent}\ \isabound{{\isasymGamma}}\ {\isacharparenleft}{\kern0pt}\isavar{sMem}\ \isabound{x}\ \isabound{a}{\isacharparenright}{\kern0pt}\ {\isasymlongrightarrow}\ \isavar{ent}\ \isabound{{\isasymGamma}}\ {\isacharparenleft}{\kern0pt}\isaconst{rga{\isachardot}{\kern0pt}trmApp}\ \isabound{f}\ \isabound{x}{\isacharparenright}{\kern0pt}\ {\isasymlongrightarrow}\ \isavar{ent}\ \isabound{{\isasymGamma}}\ {\isacharparenleft}{\kern0pt}\isavar{sMem}\ \isabound{x}\ {\isacharparenleft}{\kern0pt}\isavar{sSep}\ \isabound{a}\ \isabound{f}{\isacharparenright}{\kern0pt}{\isacharparenright}{\kern0pt}{\isacharparenright}{\kern0pt}}%
}%
\SNIP{Hybrids-Paper-Statements:thm:gsetW-ext-bati-def-0}{%
\isakeywordONE{thm}\isamarkupfalse%
\ gsetW{\isacharunderscore}{\kern0pt}ext{\isacharunderscore}{\kern0pt}bati{\isacharunderscore}{\kern0pt}def%
\isanewline%
}%
\SNIP{Hybrids-Paper-Statements:thm:gsetW-ext-bati-def-1}{%
\isa{\isaconst{gsetW{\isacharunderscore}{\kern0pt}ext{\isacharunderscore}{\kern0pt}bati}\ \isavar{sS}\ \isavar{sEq}\ \isavar{sMem}\ \isavar{sAll}\ \isavar{W}\ \isavar{HS}\ \isavar{ent}\ {\isasymequiv}\ \isaconst{gsetW{\isacharunderscore}{\kern0pt}ext}\ \isavar{sS}\ \isavar{sEq}\ \isavar{sMem}\ \isavar{sAll}\ \isavar{W}\ \isavar{HS}\ \isavar{ent}\ {\isasymand}\ \isaconst{gsetW{\isacharunderscore}{\kern0pt}bati}\ \isavar{sS}\ \isavar{sEq}\ \isavar{sMem}\ \isavar{sAll}\ \isavar{W}\ \isavar{HS}\ \isavar{ent}}%
}%
\SNIP{Hybrids-Paper-Statements:thm:gset-ext-bati-def-0}{%
\isakeywordONE{thm}\isamarkupfalse%
\ gset{\isacharunderscore}{\kern0pt}ext{\isacharunderscore}{\kern0pt}bati{\isacharunderscore}{\kern0pt}def%
\isanewline%
}%
\SNIP{Hybrids-Paper-Statements:thm:gset-ext-bati-def-1}{%
\isa{\isaconst{gset{\isacharunderscore}{\kern0pt}ext{\isacharunderscore}{\kern0pt}bati}\ \isavar{sS}\ \isavar{sEq}\ \isavar{sMem}\ \isavar{sAll}\ \isavar{ent}\ {\isasymequiv}\ \isaconst{gset{\isacharunderscore}{\kern0pt}ext}\ \isavar{sS}\ \isavar{sEq}\ \isavar{sMem}\ \isavar{sAll}\ \isavar{ent}\ {\isasymand}\ \isaconst{gset{\isacharunderscore}{\kern0pt}bati}\ \isavar{sS}\ \isavar{sEq}\ \isavar{sMem}\ \isavar{sAll}\ \isavar{ent}}%
}%
\SNIP{Hybrids-Paper-Statements:thm:gzf-hf-def-0}{%
\isakeywordONE{thm}\isamarkupfalse%
\ gzf{\isacharunderscore}{\kern0pt}hf{\isacharunderscore}{\kern0pt}def%
\isanewline%
}%
\SNIP{Hybrids-Paper-Statements:thm:gzf-hf-def-1}{%
\isa{\isaconst{gzf{\isacharunderscore}{\kern0pt}hf}\ \isavar{sS}\ \isavar{sEq}\ \isavar{sMem}\ \isavar{sAll}\ \isavar{ent}\ \isavar{sEmp}\ \isavar{sPair}\ \isavar{sUni}\ \isavar{sPow}\ \isavar{sSep}\ \isavar{sRep}\ \isavar{sCh}\ {\isasymequiv}\ \isaconst{gzf{\isacharunderscore}{\kern0pt}hf{\isacharunderscore}{\kern0pt}minus}\ \isavar{sS}\ \isavar{sEq}\ \isavar{sMem}\ \isavar{sAll}\ \isavar{ent}\ \isavar{sEmp}\ \isavar{sPair}\ \isavar{sUni}\ \isavar{sPow}\ \isavar{sSep}\ \isavar{sRep}\ \isavar{sCh}\ {\isasymand}\ \isaconst{gset{\isacharunderscore}{\kern0pt}sati}\ \isavar{sS}\ \isavar{sEq}\ \isavar{sMem}\ \isavar{sAll}\ \isavar{ent}}%
}%
\SNIP{Hybrids-Paper-Statements:thm:gz-det-def-0}{%
\isakeywordONE{thm}\isamarkupfalse%
\ gz{\isacharunderscore}{\kern0pt}det{\isacharunderscore}{\kern0pt}def%
\isanewline%
}%
\SNIP{Hybrids-Paper-Statements:thm:gz-det-def-1}{%
\isa{\isaconst{gz{\isacharunderscore}{\kern0pt}det}\ \isavar{mem}\ \isavar{memp}\ \isavar{mpair}\ \isavar{muni}\ \isavar{mpow}\ \isavar{mrep}\ \isavar{msep}\ \isavar{momg}\ \isavar{mch}\ \isavar{gzh}\ \isavar{gzv}\ {\isasymequiv}\ \isaconst{gz{\isacharunderscore}{\kern0pt}fp}\ \isavar{mem}\ \isavar{memp}\ \isavar{mpair}\ \isavar{muni}\ \isavar{mpow}\ \isavar{mrep}\ \isavar{msep}\ \isavar{momg}\ \isavar{mch}\ \isavar{gzh}\ \isavar{gzv}\ {\isasymand}\ \isaconst{gz{\isacharunderscore}{\kern0pt}det{\isacharunderscore}{\kern0pt}axioms}\ \isavar{gzh}\ \isavar{gzv}}%
}%
\SNIP{Hybrids-Paper-Statements:thm:gz-det-axioms-def-0}{%
\isakeywordONE{thm}\isamarkupfalse%
\ gz{\isacharunderscore}{\kern0pt}det{\isacharunderscore}{\kern0pt}axioms{\isacharunderscore}{\kern0pt}def%
\isanewline%
}%
\SNIP{Hybrids-Paper-Statements:thm:gz-det-axioms-def-1}{%
\isa{\isaconst{gz{\isacharunderscore}{\kern0pt}det{\isacharunderscore}{\kern0pt}axioms}\ \isavar{gzh}\ \isavar{gzv}\ {\isasymequiv}\ {\isacharparenleft}{\kern0pt}{\isasymforall}\isabound{{\isasymrho}}\ \isabound{t}\ \isabound{w}{\isachardot}{\kern0pt}\ \isavar{gzh}\ \isabound{{\isasymrho}}\ \isabound{t}\ \isabound{w}\ {\isasymlongrightarrow}\ {\isacharparenleft}{\kern0pt}{\isasymforall}\isabound{w{\isacharprime}{\kern0pt}}{\isachardot}{\kern0pt}\ \isavar{gzh}\ \isabound{{\isasymrho}}\ \isabound{t}\ \isabound{w{\isacharprime}{\kern0pt}}\ {\isasymlongrightarrow}\ \isabound{w{\isacharprime}{\kern0pt}}\ {\isacharequal}{\kern0pt}\ \isabound{w}{\isacharparenright}{\kern0pt}\ {\isasymand}\ {\isacharparenleft}{\kern0pt}{\isasymforall}\isabound{r}{\isachardot}{\kern0pt}\ {\isasymnot}\ \isavar{gzv}\ \isabound{{\isasymrho}}\ \isabound{t}\ \isabound{r}{\isacharparenright}{\kern0pt}{\isacharparenright}{\kern0pt}\ {\isasymand}\ {\isacharparenleft}{\kern0pt}{\isasymforall}\isabound{{\isasymrho}}\ \isabound{t}\ \isabound{r}{\isachardot}{\kern0pt}\ \isavar{gzv}\ \isabound{{\isasymrho}}\ \isabound{t}\ \isabound{r}\ {\isasymlongrightarrow}\ {\isacharparenleft}{\kern0pt}{\isasymforall}\isabound{r{\isacharprime}{\kern0pt}}{\isachardot}{\kern0pt}\ \isavar{gzv}\ \isabound{{\isasymrho}}\ \isabound{t}\ \isabound{r{\isacharprime}{\kern0pt}}\ {\isasymlongrightarrow}\ \isabound{r{\isacharprime}{\kern0pt}}\ {\isacharequal}{\kern0pt}\ \isabound{r}{\isacharparenright}{\kern0pt}\ {\isasymand}\ {\isacharparenleft}{\kern0pt}{\isasymforall}\isabound{w}{\isachardot}{\kern0pt}\ {\isasymnot}\ \isavar{gzh}\ \isabound{{\isasymrho}}\ \isabound{t}\ \isabound{w}{\isacharparenright}{\kern0pt}{\isacharparenright}{\kern0pt}}%
}%
\SNIP{Hybrids-Paper-Statements:thm:cl-allE-def-0}{%
\isakeywordONE{thm}\isamarkupfalse%
\ cl{\isacharunderscore}{\kern0pt}allE{\isacharunderscore}{\kern0pt}def%
\isanewline%
}%
\SNIP{Hybrids-Paper-Statements:thm:cl-allE-def-1}{%
\isa{\isaconst{cl{\isacharunderscore}{\kern0pt}allE}\ \isavar{entails}\ \isavar{trmAll}\ {\isasymequiv}\ {\isasymforall}\isabound{{\isasymGamma}}\ \isabound{b}\ \isabound{a}{\isachardot}{\kern0pt}\ \isavar{entails}\ \isabound{{\isasymGamma}}\ {\isacharparenleft}{\kern0pt}\isavar{trmAll}\ \isabound{b}{\isacharparenright}{\kern0pt}\ {\isasymlongrightarrow}\ \isavar{entails}\ {\isacharparenleft}{\kern0pt}{\isasymupharpoonleft}\isabound{{\isasymGamma}}{\isacharparenright}{\kern0pt}\ {\isacharparenleft}{\kern0pt}{\isacharbrackleft}{\kern0pt}{\isadigit{0}}\ {\isasymmapsto}\ \isabound{a}{\isacharbrackright}{\kern0pt}\ {\isasymdownharpoonright}\ \isabound{b}{\isacharparenright}{\kern0pt}}%
}%
\SNIP{Hybrids-Paper-Statements:thm:ga-allE-def-0}{%
\isakeywordONE{thm}\isamarkupfalse%
\ ga{\isacharunderscore}{\kern0pt}allE{\isacharunderscore}{\kern0pt}def%
\isanewline%
}%
\SNIP{Hybrids-Paper-Statements:thm:ga-allE-def-1}{%
\isa{\isaconst{ga{\isacharunderscore}{\kern0pt}allE}\ \isavar{entails}\ \isavar{trmAll}\ \isavar{trmNat}\ {\isasymequiv}\ {\isasymforall}\isabound{{\isasymGamma}}\ \isabound{c}\ \isabound{a}{\isachardot}{\kern0pt}\ \isavar{entails}\ \isabound{{\isasymGamma}}\ {\isacharparenleft}{\kern0pt}\isavar{trmAll}\ \isabound{c}{\isacharparenright}{\kern0pt}\ {\isasymlongrightarrow}\ \isavar{entails}\ \isabound{{\isasymGamma}}\ {\isacharparenleft}{\kern0pt}\isavar{trmNat}\ \isabound{a}{\isacharparenright}{\kern0pt}\ {\isasymlongrightarrow}\ \isavar{entails}\ {\isacharparenleft}{\kern0pt}{\isasymupharpoonleft}\isabound{{\isasymGamma}}{\isacharparenright}{\kern0pt}\ {\isacharparenleft}{\kern0pt}{\isacharbrackleft}{\kern0pt}{\isadigit{0}}{\isasymZpinj}{\isasymupharpoonleft}\isabound{a}{\isacharbrackright}{\kern0pt}\isabound{c}{\isacharparenright}{\kern0pt}}%
}%
\SNIP{Hybrids-Paper-Statements:thm:gd-allE-def-0}{%
\isakeywordONE{thm}\isamarkupfalse%
\ gd{\isacharunderscore}{\kern0pt}allE{\isacharunderscore}{\kern0pt}def%
\isanewline%
}%
\SNIP{Hybrids-Paper-Statements:thm:gd-allE-def-1}{%
\isa{\isaconst{gd{\isacharunderscore}{\kern0pt}allE}\ \isavar{entails}\ \isavar{trmAll}\ \isavar{trmTypeObj}\ {\isasymequiv}\ {\isasymforall}\isabound{{\isasymGamma}}\ \isabound{b}\ \isabound{a}{\isachardot}{\kern0pt}\ \isavar{entails}\ \isabound{{\isasymGamma}}\ {\isacharparenleft}{\kern0pt}\isavar{trmAll}\ \isabound{b}{\isacharparenright}{\kern0pt}\ {\isasymlongrightarrow}\ \isavar{entails}\ \isabound{{\isasymGamma}}\ {\isacharparenleft}{\kern0pt}\isavar{trmTypeObj}\ \isabound{a}{\isacharparenright}{\kern0pt}\ {\isasymlongrightarrow}\ \isavar{entails}\ {\isacharparenleft}{\kern0pt}{\isasymupharpoonleft}\isabound{{\isasymGamma}}{\isacharparenright}{\kern0pt}\ {\isacharparenleft}{\kern0pt}{\isacharbrackleft}{\kern0pt}{\isadigit{0}}\ {\isasymmapsto}\ {\isasymupharpoonleft}\isabound{a}{\isacharbrackright}{\kern0pt}\ {\isasymdownharpoonright}\ \isabound{b}{\isacharparenright}{\kern0pt}}%
}%
\SNIP{Hybrids-Paper-Statements:thm:cl-allI-def-0}{%
\isakeywordONE{thm}\isamarkupfalse%
\ cl{\isacharunderscore}{\kern0pt}allI{\isacharunderscore}{\kern0pt}def%
\isanewline%
}%
\SNIP{Hybrids-Paper-Statements:thm:cl-allI-def-1}{%
\isa{\isaconst{cl{\isacharunderscore}{\kern0pt}allI}\ \isavar{entails}\ \isavar{trmAll}\ {\isasymequiv}\ {\isasymforall}\isabound{{\isasymGamma}}\ \isabound{b}{\isachardot}{\kern0pt}\ \isavar{entails}\ {\isacharparenleft}{\kern0pt}{\isasymupharpoonleft}\isabound{{\isasymGamma}}{\isacharparenright}{\kern0pt}\ \isabound{b}\ {\isasymlongrightarrow}\ \isavar{entails}\ \isabound{{\isasymGamma}}\ {\isacharparenleft}{\kern0pt}\isavar{trmAll}\ \isabound{b}{\isacharparenright}{\kern0pt}}%
}%
\SNIP{Hybrids-Paper-Statements:thm:ga-allI-def-0}{%
\isakeywordONE{thm}\isamarkupfalse%
\ ga{\isacharunderscore}{\kern0pt}allI{\isacharunderscore}{\kern0pt}def%
\isanewline%
}%
\SNIP{Hybrids-Paper-Statements:thm:ga-allI-def-1}{%
\isa{\isaconst{ga{\isacharunderscore}{\kern0pt}allI}\ \isavar{entails}\ \isavar{trmAll}\ \isavar{trmNat}\ {\isasymequiv}\ {\isasymforall}\isabound{{\isasymGamma}}\ \isabound{c}{\isachardot}{\kern0pt}\ \isavar{entails}\ {\isacharparenleft}{\kern0pt}\isavar{trmNat}\ \isactrlbold v\isactrlsub {\isadigit{0}}\ {\isasymtriangleright}\ {\isasymupharpoonleft}\isabound{{\isasymGamma}}{\isacharparenright}{\kern0pt}\ \isabound{c}\ {\isasymlongrightarrow}\ \isavar{entails}\ \isabound{{\isasymGamma}}\ {\isacharparenleft}{\kern0pt}\isavar{trmAll}\ \isabound{c}{\isacharparenright}{\kern0pt}}%
}%
\SNIP{Hybrids-Paper-Statements:thm:gd-allI-def-0}{%
\isakeywordONE{thm}\isamarkupfalse%
\ gd{\isacharunderscore}{\kern0pt}allI{\isacharunderscore}{\kern0pt}def%
\isanewline%
}%
\SNIP{Hybrids-Paper-Statements:thm:gd-allI-def-1}{%
\isa{\isaconst{gd{\isacharunderscore}{\kern0pt}allI}\ \isavar{entails}\ \isavar{trmAll}\ \isavar{trmTypeObj}\ {\isasymequiv}\ {\isasymforall}\isabound{{\isasymGamma}}\ \isabound{b}{\isachardot}{\kern0pt}\ \isavar{entails}\ {\isacharparenleft}{\kern0pt}\isavar{trmTypeObj}\ \isactrlbold v\isactrlsub {\isadigit{0}}\ {\isasymtriangleright}\ {\isasymupharpoonleft}\isabound{{\isasymGamma}}{\isacharparenright}{\kern0pt}\ \isabound{b}\ {\isasymlongrightarrow}\ \isavar{entails}\ \isabound{{\isasymGamma}}\ {\isacharparenleft}{\kern0pt}\isavar{trmAll}\ \isabound{b}{\isacharparenright}{\kern0pt}}%
}%
\SNIP{Hybrids-Paper-Statements:thm:ga-allTI-def-0}{%
\isakeywordONE{thm}\isamarkupfalse%
\ ga{\isacharunderscore}{\kern0pt}allTI{\isacharunderscore}{\kern0pt}def%
\isanewline%
}%
\SNIP{Hybrids-Paper-Statements:thm:ga-allTI-def-1}{%
\isa{\isaconst{ga{\isacharunderscore}{\kern0pt}allTI}\ \isavar{entails}\ \isavar{trmAll}\ \isavar{trmTypeBool}\ {\isasymequiv}\ {\isasymforall}\isabound{{\isasymGamma}}\ \isabound{b}{\isachardot}{\kern0pt}\ \isavar{entails}\ \isabound{{\isasymGamma}}\ {\isacharparenleft}{\kern0pt}\isavar{trmAll}\ {\isacharparenleft}{\kern0pt}\isavar{trmTypeBool}\ \isabound{b}{\isacharparenright}{\kern0pt}{\isacharparenright}{\kern0pt}\ {\isasymlongrightarrow}\ \isavar{entails}\ \isabound{{\isasymGamma}}\ {\isacharparenleft}{\kern0pt}\isavar{trmTypeBool}\ {\isacharparenleft}{\kern0pt}\isavar{trmAll}\ \isabound{b}{\isacharparenright}{\kern0pt}{\isacharparenright}{\kern0pt}}%
}%
\SNIP{Hybrids-Paper-Statements:thm:ir-cut-def-0}{%
\isakeywordONE{thm}\isamarkupfalse%
\ ir{\isacharunderscore}{\kern0pt}cut{\isacharunderscore}{\kern0pt}def%
\isanewline%
}%
\SNIP{Hybrids-Paper-Statements:thm:ir-cut-def-1}{%
\isa{\isaconst{ir{\isacharunderscore}{\kern0pt}cut}\ \isavar{entails}\ {\isasymequiv}\ {\isasymforall}\isabound{{\isasymGamma}}\ \isabound{a}\ \isabound{c}{\isachardot}{\kern0pt}\ \isavar{entails}\ \isabound{{\isasymGamma}}\ \isabound{a}\ {\isasymlongrightarrow}\ \isavar{entails}\ {\isacharparenleft}{\kern0pt}\isabound{a}\ {\isasymtriangleright}\ \isabound{{\isasymGamma}}{\isacharparenright}{\kern0pt}\ \isabound{c}\ {\isasymlongrightarrow}\ \isavar{entails}\ \isabound{{\isasymGamma}}\ \isabound{c}}%
}%
\SNIP{Hybrids-Paper-Statements:thm:gd-disj-def-0}{%
\isakeywordONE{thm}\isamarkupfalse%
\ gd{\isacharunderscore}{\kern0pt}disj{\isacharunderscore}{\kern0pt}def%
\isanewline%
}%
\SNIP{Hybrids-Paper-Statements:thm:gd-disj-def-1}{%
\isa{\isaconst{gd{\isacharunderscore}{\kern0pt}disj}\ \isavar{wff}\ \isavar{entails}\ \isavar{trmTypeTrue}\ \isavar{trmTypeFalse}\ \isavar{trmOr}\ {\isasymequiv}\ {\isacharparenleft}{\kern0pt}{\isacharparenleft}{\kern0pt}{\isasymforall}\isabound{{\isasymGamma}}\ \isabound{a}\ \isabound{b}{\isachardot}{\kern0pt}\ \isavar{entails}\ \isabound{{\isasymGamma}}\ {\isacharparenleft}{\kern0pt}\isavar{trmTypeTrue}\ \isabound{a}{\isacharparenright}{\kern0pt}\ {\isasymlongrightarrow}\ \isavar{wff}\ \isabound{b}\ {\isasymlongrightarrow}\ \isavar{entails}\ \isabound{{\isasymGamma}}\ {\isacharparenleft}{\kern0pt}\isavar{trmTypeTrue}\ {\isacharparenleft}{\kern0pt}\isavar{trmOr}\ \isabound{a}\ \isabound{b}{\isacharparenright}{\kern0pt}{\isacharparenright}{\kern0pt}{\isacharparenright}{\kern0pt}\ {\isasymand}\ {\isacharparenleft}{\kern0pt}{\isasymforall}\isabound{{\isasymGamma}}\ \isabound{b}\ \isabound{a}{\isachardot}{\kern0pt}\ \isavar{entails}\ \isabound{{\isasymGamma}}\ {\isacharparenleft}{\kern0pt}\isavar{trmTypeTrue}\ \isabound{b}{\isacharparenright}{\kern0pt}\ {\isasymlongrightarrow}\ \isavar{wff}\ \isabound{a}\ {\isasymlongrightarrow}\ \isavar{entails}\ \isabound{{\isasymGamma}}\ {\isacharparenleft}{\kern0pt}\isavar{trmTypeTrue}\ {\isacharparenleft}{\kern0pt}\isavar{trmOr}\ \isabound{a}\ \isabound{b}{\isacharparenright}{\kern0pt}{\isacharparenright}{\kern0pt}{\isacharparenright}{\kern0pt}\ {\isasymand}\ {\isacharparenleft}{\kern0pt}{\isasymforall}\isabound{{\isasymGamma}}\ \isabound{a}\ \isabound{b}\ \isabound{c}{\isachardot}{\kern0pt}\ \isavar{entails}\ \isabound{{\isasymGamma}}\ {\isacharparenleft}{\kern0pt}\isavar{trmTypeTrue}\ {\isacharparenleft}{\kern0pt}\isavar{trmOr}\ \isabound{a}\ \isabound{b}{\isacharparenright}{\kern0pt}{\isacharparenright}{\kern0pt}\ {\isasymlongrightarrow}\ \isavar{entails}\ {\isacharparenleft}{\kern0pt}\isavar{trmTypeTrue}\ \isabound{a}\ {\isasymtriangleright}\ \isabound{{\isasymGamma}}{\isacharparenright}{\kern0pt}\ \isabound{c}\ {\isasymlongrightarrow}\ \isavar{entails}\ {\isacharparenleft}{\kern0pt}\isavar{trmTypeTrue}\ \isabound{b}\ {\isasymtriangleright}\ \isabound{{\isasymGamma}}{\isacharparenright}{\kern0pt}\ \isabound{c}\ {\isasymlongrightarrow}\ \isavar{entails}\ \isabound{{\isasymGamma}}\ \isabound{c}{\isacharparenright}{\kern0pt}{\isacharparenright}{\kern0pt}\ {\isasymand}\ {\isacharparenleft}{\kern0pt}{\isasymforall}\isabound{{\isasymGamma}}\ \isabound{a}\ \isabound{b}{\isachardot}{\kern0pt}\ \isavar{entails}\ \isabound{{\isasymGamma}}\ {\isacharparenleft}{\kern0pt}\isavar{trmTypeFalse}\ \isabound{a}{\isacharparenright}{\kern0pt}\ {\isasymlongrightarrow}\ \isavar{entails}\ \isabound{{\isasymGamma}}\ {\isacharparenleft}{\kern0pt}\isavar{trmTypeFalse}\ \isabound{b}{\isacharparenright}{\kern0pt}\ {\isasymlongrightarrow}\ \isavar{entails}\ \isabound{{\isasymGamma}}\ {\isacharparenleft}{\kern0pt}\isavar{trmTypeFalse}\ {\isacharparenleft}{\kern0pt}\isavar{trmOr}\ \isabound{a}\ \isabound{b}{\isacharparenright}{\kern0pt}{\isacharparenright}{\kern0pt}{\isacharparenright}{\kern0pt}\ {\isasymand}\ {\isacharparenleft}{\kern0pt}{\isasymforall}\isabound{{\isasymGamma}}\ \isabound{a}\ \isabound{b}{\isachardot}{\kern0pt}\ \isavar{entails}\ \isabound{{\isasymGamma}}\ {\isacharparenleft}{\kern0pt}\isavar{trmTypeFalse}\ {\isacharparenleft}{\kern0pt}\isavar{trmOr}\ \isabound{a}\ \isabound{b}{\isacharparenright}{\kern0pt}{\isacharparenright}{\kern0pt}\ {\isasymlongrightarrow}\ \isavar{entails}\ \isabound{{\isasymGamma}}\ {\isacharparenleft}{\kern0pt}\isavar{trmTypeFalse}\ \isabound{a}{\isacharparenright}{\kern0pt}{\isacharparenright}{\kern0pt}\ {\isasymand}\ {\isacharparenleft}{\kern0pt}{\isasymforall}\isabound{{\isasymGamma}}\ \isabound{a}\ \isabound{b}{\isachardot}{\kern0pt}\ \isavar{entails}\ \isabound{{\isasymGamma}}\ {\isacharparenleft}{\kern0pt}\isavar{trmTypeFalse}\ {\isacharparenleft}{\kern0pt}\isavar{trmOr}\ \isabound{a}\ \isabound{b}{\isacharparenright}{\kern0pt}{\isacharparenright}{\kern0pt}\ {\isasymlongrightarrow}\ \isavar{entails}\ \isabound{{\isasymGamma}}\ {\isacharparenleft}{\kern0pt}\isavar{trmTypeFalse}\ \isabound{b}{\isacharparenright}{\kern0pt}{\isacharparenright}{\kern0pt}}%
}%
\SNIP{Hybrids-Paper-Statements:thm:cl-prop-disj-def-0}{%
\isakeywordONE{thm}\isamarkupfalse%
\ cl{\isacharunderscore}{\kern0pt}prop{\isacharunderscore}{\kern0pt}disj{\isacharunderscore}{\kern0pt}def%
\isanewline%
}%
\SNIP{Hybrids-Paper-Statements:thm:cl-prop-disj-def-1}{%
\isa{\isaconst{cl{\isacharunderscore}{\kern0pt}prop{\isacharunderscore}{\kern0pt}disj}\ \isavar{wff}\ \isavar{entails}\ \isavar{trmNeg}\ \isavar{trmOr}\ {\isasymequiv}\ \isaconst{cl{\isacharunderscore}{\kern0pt}prop{\isacharunderscore}{\kern0pt}neg}\ \isavar{wff}\ \isavar{entails}\ \isavar{trmNeg}\ {\isasymand}\ \isaconst{cl{\isacharunderscore}{\kern0pt}disj}\ \isavar{entails}\ \isavar{trmOr}\ {\isasymand}\ \isaconst{trm{\isacharunderscore}{\kern0pt}or{\isacharunderscore}{\kern0pt}wff}\ \isavar{wff}\ \isavar{trmOr}}%
}%
\SNIP{Hybrids-Paper-Statements:thm:cl-disj-def-0}{%
\isakeywordONE{thm}\isamarkupfalse%
\ cl{\isacharunderscore}{\kern0pt}disj{\isacharunderscore}{\kern0pt}def%
\isanewline%
}%
\SNIP{Hybrids-Paper-Statements:thm:cl-disj-def-1}{%
\isa{\isaconst{cl{\isacharunderscore}{\kern0pt}disj}\ \isavar{entails}\ \isavar{trmOr}\ {\isasymequiv}\ {\isacharparenleft}{\kern0pt}{\isasymforall}\isabound{{\isasymGamma}}\ \isabound{a}\ \isabound{b}{\isachardot}{\kern0pt}\ \isavar{entails}\ \isabound{{\isasymGamma}}\ \isabound{a}\ {\isasymlongrightarrow}\ \isavar{entails}\ \isabound{{\isasymGamma}}\ {\isacharparenleft}{\kern0pt}\isavar{trmOr}\ \isabound{a}\ \isabound{b}{\isacharparenright}{\kern0pt}{\isacharparenright}{\kern0pt}\ {\isasymand}\ {\isacharparenleft}{\kern0pt}{\isasymforall}\isabound{{\isasymGamma}}\ \isabound{b}\ \isabound{a}{\isachardot}{\kern0pt}\ \isavar{entails}\ \isabound{{\isasymGamma}}\ \isabound{b}\ {\isasymlongrightarrow}\ \isavar{entails}\ \isabound{{\isasymGamma}}\ {\isacharparenleft}{\kern0pt}\isavar{trmOr}\ \isabound{a}\ \isabound{b}{\isacharparenright}{\kern0pt}{\isacharparenright}{\kern0pt}\ {\isasymand}\ {\isacharparenleft}{\kern0pt}{\isasymforall}\isabound{{\isasymGamma}}\ \isabound{a}\ \isabound{b}\ \isabound{c}{\isachardot}{\kern0pt}\ \isavar{entails}\ \isabound{{\isasymGamma}}\ {\isacharparenleft}{\kern0pt}\isavar{trmOr}\ \isabound{a}\ \isabound{b}{\isacharparenright}{\kern0pt}\ {\isasymlongrightarrow}\ \isavar{entails}\ {\isacharparenleft}{\kern0pt}\isabound{a}\ {\isasymtriangleright}\ \isabound{{\isasymGamma}}{\isacharparenright}{\kern0pt}\ \isabound{c}\ {\isasymlongrightarrow}\ \isavar{entails}\ {\isacharparenleft}{\kern0pt}\isabound{b}\ {\isasymtriangleright}\ \isabound{{\isasymGamma}}{\isacharparenright}{\kern0pt}\ \isabound{c}\ {\isasymlongrightarrow}\ \isavar{entails}\ \isabound{{\isasymGamma}}\ \isabound{c}{\isacharparenright}{\kern0pt}}%
}%
\SNIP{Hybrids-Paper-Statements:thm:cl-dnegE-def-0}{%
\isakeywordONE{thm}\isamarkupfalse%
\ cl{\isacharunderscore}{\kern0pt}dnegE{\isacharunderscore}{\kern0pt}def%
\isanewline%
}%
\SNIP{Hybrids-Paper-Statements:thm:cl-dnegE-def-1}{%
\isa{\isaconst{cl{\isacharunderscore}{\kern0pt}dnegE}\ \isavar{entails}\ \isavar{trmNeg}\ {\isasymequiv}\ {\isasymforall}\isabound{{\isasymGamma}}\ \isabound{a}{\isachardot}{\kern0pt}\ \isavar{entails}\ \isabound{{\isasymGamma}}\ {\isacharparenleft}{\kern0pt}\isavar{trmNeg}\ {\isacharparenleft}{\kern0pt}\isavar{trmNeg}\ \isabound{a}{\isacharparenright}{\kern0pt}{\isacharparenright}{\kern0pt}\ {\isasymlongrightarrow}\ \isavar{entails}\ \isabound{{\isasymGamma}}\ \isabound{a}}%
}%
\SNIP{Hybrids-Paper-Statements:thm:gd-neg-def-0}{%
\isakeywordONE{thm}\isamarkupfalse%
\ gd{\isacharunderscore}{\kern0pt}neg{\isacharunderscore}{\kern0pt}def%
\isanewline%
}%
\SNIP{Hybrids-Paper-Statements:thm:gd-neg-def-1}{%
\isa{\isaconst{gd{\isacharunderscore}{\kern0pt}neg}\ \isavar{entails}\ \isavar{trmTypeTrue}\ \isavar{trmTypeFalse}\ \isavar{trmNeg}\ {\isasymequiv}\ {\isacharparenleft}{\kern0pt}{\isasymforall}\isabound{{\isasymGamma}}\ \isabound{a}{\isachardot}{\kern0pt}\ \isavar{entails}\ \isabound{{\isasymGamma}}\ {\isacharparenleft}{\kern0pt}\isavar{trmTypeTrue}\ \isabound{a}{\isacharparenright}{\kern0pt}\ {\isacharequal}{\kern0pt}\ \isavar{entails}\ \isabound{{\isasymGamma}}\ {\isacharparenleft}{\kern0pt}\isavar{trmTypeFalse}\ {\isacharparenleft}{\kern0pt}\isavar{trmNeg}\ \isabound{a}{\isacharparenright}{\kern0pt}{\isacharparenright}{\kern0pt}{\isacharparenright}{\kern0pt}\ {\isasymand}\ {\isacharparenleft}{\kern0pt}{\isasymforall}\isabound{{\isasymGamma}}\ \isabound{a}{\isachardot}{\kern0pt}\ \isavar{entails}\ \isabound{{\isasymGamma}}\ {\isacharparenleft}{\kern0pt}\isavar{trmTypeFalse}\ \isabound{a}{\isacharparenright}{\kern0pt}\ {\isacharequal}{\kern0pt}\ \isavar{entails}\ \isabound{{\isasymGamma}}\ {\isacharparenleft}{\kern0pt}\isavar{trmTypeTrue}\ {\isacharparenleft}{\kern0pt}\isavar{trmNeg}\ \isabound{a}{\isacharparenright}{\kern0pt}{\isacharparenright}{\kern0pt}{\isacharparenright}{\kern0pt}}%
}%
\SNIP{Hybrids-Paper-Statements:thm:cl-prop-neg-def-0}{%
\isakeywordONE{thm}\isamarkupfalse%
\ cl{\isacharunderscore}{\kern0pt}prop{\isacharunderscore}{\kern0pt}neg{\isacharunderscore}{\kern0pt}def%
\isanewline%
}%
\SNIP{Hybrids-Paper-Statements:thm:cl-prop-neg-def-1}{%
\isa{\isaconst{cl{\isacharunderscore}{\kern0pt}prop{\isacharunderscore}{\kern0pt}neg}\ \isavar{wff}\ \isavar{entails}\ \isavar{trmNeg}\ {\isasymequiv}\ {\isacharparenleft}{\kern0pt}\isaconst{ir{\isacharunderscore}{\kern0pt}struct}\ \isavar{wff}\ \isavar{entails}\ {\isasymand}\ \isaconst{cl{\isacharunderscore}{\kern0pt}neg}\ \isavar{wff}\ \isavar{entails}\ \isavar{trmNeg}{\isacharparenright}{\kern0pt}\ {\isasymand}\ \isaconst{entails{\isacharunderscore}{\kern0pt}wff}\ \isavar{wff}\ \isavar{entails}\ {\isasymand}\ \isaconst{trm{\isacharunderscore}{\kern0pt}neg{\isacharunderscore}{\kern0pt}wff}\ \isavar{wff}\ \isavar{trmNeg}}%
}%
\SNIP{Hybrids-Paper-Statements:thm:ga-eqTI-def-0}{%
\isakeywordONE{thm}\isamarkupfalse%
\ ga{\isacharunderscore}{\kern0pt}eqTI{\isacharunderscore}{\kern0pt}def%
\isanewline%
}%
\SNIP{Hybrids-Paper-Statements:thm:ga-eqTI-def-1}{%
\isa{\isaconst{ga{\isacharunderscore}{\kern0pt}eqTI}\ \isavar{entails}\ \isavar{trmEq}\ \isavar{trmNat}\ \isavar{trmTypeBool}\ {\isasymequiv}\ {\isasymforall}\isabound{{\isasymGamma}}\ \isabound{a}\ \isabound{b}{\isachardot}{\kern0pt}\ \isavar{entails}\ \isabound{{\isasymGamma}}\ {\isacharparenleft}{\kern0pt}\isavar{trmNat}\ \isabound{a}{\isacharparenright}{\kern0pt}\ {\isasymlongrightarrow}\ \isavar{entails}\ \isabound{{\isasymGamma}}\ {\isacharparenleft}{\kern0pt}\isavar{trmNat}\ \isabound{b}{\isacharparenright}{\kern0pt}\ {\isasymlongrightarrow}\ \isavar{entails}\ \isabound{{\isasymGamma}}\ {\isacharparenleft}{\kern0pt}\isavar{trmTypeBool}\ {\isacharparenleft}{\kern0pt}\isavar{trmEq}\ \isabound{a}\ \isabound{b}{\isacharparenright}{\kern0pt}{\isacharparenright}{\kern0pt}}%
}%
\SNIP{Hybrids-Paper-Statements:thm:ir-hyp-def-0}{%
\isakeywordONE{thm}\isamarkupfalse%
\ ir{\isacharunderscore}{\kern0pt}hyp{\isacharunderscore}{\kern0pt}def%
\isanewline%
}%
\SNIP{Hybrids-Paper-Statements:thm:ir-hyp-def-1}{%
\isa{\isaconst{ir{\isacharunderscore}{\kern0pt}hyp}\ \isavar{wff}\ \isavar{entails}\ {\isasymequiv}\ {\isasymforall}\isabound{c}\ \isabound{{\isasymGamma}}{\isachardot}{\kern0pt}\ \isavar{wff}\ \isabound{c}\ {\isasymlongrightarrow}\ \isavar{entails}\ {\isacharparenleft}{\kern0pt}\isabound{c}\ {\isasymtriangleright}\ \isabound{{\isasymGamma}}{\isacharparenright}{\kern0pt}\ \isabound{c}}%
}%
\SNIP{Hybrids-Paper-Statements:thm:gd-prop-minimal-def-0}{%
\isakeywordONE{thm}\isamarkupfalse%
\ gd{\isacharunderscore}{\kern0pt}prop{\isacharunderscore}{\kern0pt}minimal{\isacharunderscore}{\kern0pt}def%
\isanewline%
}%
\SNIP{Hybrids-Paper-Statements:thm:gd-prop-minimal-def-1}{%
\isa{\isaconst{gd{\isacharunderscore}{\kern0pt}prop{\isacharunderscore}{\kern0pt}minimal}\ \isavar{wft}\ \isavar{wff}\ \isavar{entails}\ \isavar{trmNeg}\ \isavar{trmOr}\ {\isasymequiv}\ {\isacharparenleft}{\kern0pt}\isaconst{well{\isacharunderscore}{\kern0pt}formed{\isacharunderscore}{\kern0pt}predterm}\ \isavar{wft}\ \isavar{wff}\ {\isasymand}\ \isaconst{entails{\isacharunderscore}{\kern0pt}wff}\ \isavar{wff}\ \isavar{entails}\ {\isasymand}\ \isaconst{gd{\isacharunderscore}{\kern0pt}strcut}\ \isavar{wff}\ \isavar{entails}{\isacharparenright}{\kern0pt}\ {\isasymand}\ \isaconst{gd{\isacharunderscore}{\kern0pt}neg{\isacharunderscore}{\kern0pt}minimal}\ \isavar{wff}\ \isavar{entails}\ \isavar{trmNeg}\ {\isasymand}\ \isaconst{gd{\isacharunderscore}{\kern0pt}or{\isacharunderscore}{\kern0pt}minimal}\ \isavar{wff}\ \isavar{entails}\ \isavar{trmNeg}\ \isavar{trmOr}\ {\isasymand}\ \isaconst{trm{\isacharunderscore}{\kern0pt}neg{\isacharunderscore}{\kern0pt}wff}\ \isavar{wff}\ \isavar{trmNeg}}%
}%
\SNIP{Hybrids-Paper-Statements:thm:gd-prop-neg-truth-def-0}{%
\isakeywordONE{thm}\isamarkupfalse%
\ gd{\isacharunderscore}{\kern0pt}prop{\isacharunderscore}{\kern0pt}neg{\isacharunderscore}{\kern0pt}truth{\isacharunderscore}{\kern0pt}def%
\isanewline%
}%
\SNIP{Hybrids-Paper-Statements:thm:gd-prop-neg-truth-def-1}{%
\isa{\isaconst{gd{\isacharunderscore}{\kern0pt}prop{\isacharunderscore}{\kern0pt}neg{\isacharunderscore}{\kern0pt}truth}\ \isavar{wff}\ \isavar{entails}\ \isavar{trmTypeTrue}\ \isavar{trmTypeFalse}\ \isavar{trmNeg}\ {\isasymequiv}\ \isaconst{gd{\isacharunderscore}{\kern0pt}prop{\isacharunderscore}{\kern0pt}truth}\ \isavar{wff}\ \isavar{entails}\ \isavar{trmTypeTrue}\ \isavar{trmTypeFalse}\ {\isasymand}\ \isaconst{gd{\isacharunderscore}{\kern0pt}neg}\ \isavar{entails}\ \isavar{trmTypeTrue}\ \isavar{trmTypeFalse}\ \isavar{trmNeg}\ {\isasymand}\ \isaconst{trm{\isacharunderscore}{\kern0pt}neg{\isacharunderscore}{\kern0pt}wff}\ \isavar{wff}\ \isavar{trmNeg}}%
}%
\SNIP{Hybrids-Paper-Statements:thm:gd-prop-neg-type-def-0}{%
\isakeywordONE{thm}\isamarkupfalse%
\ gd{\isacharunderscore}{\kern0pt}prop{\isacharunderscore}{\kern0pt}neg{\isacharunderscore}{\kern0pt}type{\isacharunderscore}{\kern0pt}def%
\isanewline%
}%
\SNIP{Hybrids-Paper-Statements:thm:gd-prop-neg-type-def-1}{%
\isa{\isaconst{gd{\isacharunderscore}{\kern0pt}prop{\isacharunderscore}{\kern0pt}neg{\isacharunderscore}{\kern0pt}type}\ \isavar{wff}\ \isavar{entails}\ \isavar{trmTypeTrue}\ \isavar{trmTypeFalse}\ \isavar{trmTypeBool}\ \isavar{trmNeg}\ {\isasymequiv}\ {\isacharparenleft}{\kern0pt}\isaconst{gd{\isacharunderscore}{\kern0pt}prop{\isacharunderscore}{\kern0pt}bool}\ \isavar{wff}\ \isavar{entails}\ \isavar{trmTypeTrue}\ \isavar{trmTypeFalse}\ \isavar{trmTypeBool}\ {\isasymand}\ \isaconst{gd{\isacharunderscore}{\kern0pt}neg}\ \isavar{entails}\ \isavar{trmTypeTrue}\ \isavar{trmTypeFalse}\ \isavar{trmNeg}{\isacharparenright}{\kern0pt}\ {\isasymand}\ \isaconst{trm{\isacharunderscore}{\kern0pt}type{\isacharunderscore}{\kern0pt}bool{\isacharunderscore}{\kern0pt}wff}\ \isavar{wff}\ \isavar{trmTypeBool}\ {\isasymand}\ \isaconst{trm{\isacharunderscore}{\kern0pt}neg{\isacharunderscore}{\kern0pt}wff}\ \isavar{wff}\ \isavar{trmNeg}}%
}%
\SNIP{Hybrids-Paper-Statements:thm:ga-not-allE-def-0}{%
\isakeywordONE{thm}\isamarkupfalse%
\ ga{\isacharunderscore}{\kern0pt}not{\isacharunderscore}{\kern0pt}allE{\isacharunderscore}{\kern0pt}def%
\isanewline%
}%
\SNIP{Hybrids-Paper-Statements:thm:ga-not-allE-def-1}{%
\isa{\isaconst{ga{\isacharunderscore}{\kern0pt}not{\isacharunderscore}{\kern0pt}allE}\ \isavar{entails}\ \isavar{trmNeg}\ \isavar{trmAll}\ \isavar{trmNat}\ {\isasymequiv}\ {\isasymforall}\isabound{{\isasymGamma}}\ \isabound{b}\ \isabound{c}{\isachardot}{\kern0pt}\ \isavar{entails}\ \isabound{{\isasymGamma}}\ {\isacharparenleft}{\kern0pt}\isavar{trmNeg}\ {\isacharparenleft}{\kern0pt}\isavar{trmAll}\ \isabound{b}{\isacharparenright}{\kern0pt}{\isacharparenright}{\kern0pt}\ {\isasymlongrightarrow}\ \isavar{entails}\ {\isacharparenleft}{\kern0pt}\isavar{trmNat}\ \isactrlbold v\isactrlsub {\isadigit{0}}\ {\isasymtriangleright}\ \isavar{trmNeg}\ \isabound{b}\ {\isasymtriangleright}\ {\isasymupharpoonleft}\isabound{{\isasymGamma}}{\isacharparenright}{\kern0pt}\ {\isacharparenleft}{\kern0pt}{\isasymupharpoonleft}\isabound{c}{\isacharparenright}{\kern0pt}\ {\isasymlongrightarrow}\ \isavar{entails}\ \isabound{{\isasymGamma}}\ \isabound{c}}%
}%
\SNIP{Hybrids-Paper-Statements:thm:ga-not-allI-def-0}{%
\isakeywordONE{thm}\isamarkupfalse%
\ ga{\isacharunderscore}{\kern0pt}not{\isacharunderscore}{\kern0pt}allI{\isacharunderscore}{\kern0pt}def%
\isanewline%
}%
\SNIP{Hybrids-Paper-Statements:thm:ga-not-allI-def-1}{%
\isa{\isaconst{ga{\isacharunderscore}{\kern0pt}not{\isacharunderscore}{\kern0pt}allI}\ \isavar{entails}\ \isavar{trmNeg}\ \isavar{trmAll}\ \isavar{trmNat}\ {\isasymequiv}\ {\isasymforall}\isabound{{\isasymGamma}}\ \isabound{a}\ \isabound{b}{\isachardot}{\kern0pt}\ \isavar{entails}\ \isabound{{\isasymGamma}}\ {\isacharparenleft}{\kern0pt}\isavar{trmNat}\ \isabound{a}{\isacharparenright}{\kern0pt}\ {\isasymlongrightarrow}\ \isavar{entails}\ {\isacharparenleft}{\kern0pt}{\isasymupharpoonleft}\isabound{{\isasymGamma}}{\isacharparenright}{\kern0pt}\ {\isacharparenleft}{\kern0pt}{\isacharbrackleft}{\kern0pt}{\isadigit{0}}{\isasymZpinj}{\isasymupharpoonleft}\isabound{a}{\isacharbrackright}{\kern0pt}\isavar{trmNeg}\ \isabound{b}{\isacharparenright}{\kern0pt}\ {\isasymlongrightarrow}\ \isavar{entails}\ \isabound{{\isasymGamma}}\ {\isacharparenleft}{\kern0pt}\isavar{trmNeg}\ {\isacharparenleft}{\kern0pt}\isavar{trmAll}\ \isabound{b}{\isacharparenright}{\kern0pt}{\isacharparenright}{\kern0pt}}%
}%
\SNIP{Hybrids-Paper-Statements:thm:ga-sub1-def-0}{%
\isakeywordONE{thm}\isamarkupfalse%
\ ga{\isacharunderscore}{\kern0pt}sub{\isadigit{1}}{\isacharunderscore}{\kern0pt}def%
\isanewline%
}%
\SNIP{Hybrids-Paper-Statements:thm:ga-sub1-def-1}{%
\isa{\isaconst{ga{\isacharunderscore}{\kern0pt}sub{\isadigit{1}}}\ \isavar{entails}\ \isavar{trmNat}\ {\isasymequiv}\ {\isasymforall}\isabound{{\isasymGamma}}\ \isabound{c}\ \isabound{s}\ \isabound{v}{\isachardot}{\kern0pt}\ \isavar{entails}\ \isabound{{\isasymGamma}}\ \isabound{c}\ {\isasymlongrightarrow}\ \isavar{entails}\ {\isasymemptyset}\ {\isacharparenleft}{\kern0pt}\isavar{trmNat}\ \isabound{s}{\isacharparenright}{\kern0pt}\ {\isasymlongrightarrow}\ \isavar{entails}\ {\isacharparenleft}{\kern0pt}{\isacharbrackleft}{\kern0pt}\isabound{v}{\isasymZpinj}\isabound{s}{\isacharbrackright}{\kern0pt}\isabound{{\isasymGamma}}{\isacharparenright}{\kern0pt}\ {\isacharparenleft}{\kern0pt}{\isacharbrackleft}{\kern0pt}\isabound{v}{\isasymZpinj}\isabound{s}{\isacharbrackright}{\kern0pt}\isabound{c}{\isacharparenright}{\kern0pt}}%
}%
\SNIP{Hybrids-Paper-Statements:thm:ga-subf-def-0}{%
\isakeywordONE{thm}\isamarkupfalse%
\ ga{\isacharunderscore}{\kern0pt}subf{\isacharunderscore}{\kern0pt}def%
\isanewline%
}%
\SNIP{Hybrids-Paper-Statements:thm:ga-subf-def-1}{%
\isa{\isaconst{ga{\isacharunderscore}{\kern0pt}subf}\ \isavar{entails}\ \isavar{trmNat}\ {\isasymequiv}\ {\isasymforall}\isabound{{\isasymGamma}}\ \isabound{c}\ \isabound{f}{\isachardot}{\kern0pt}\ \isavar{entails}\ \isabound{{\isasymGamma}}\ \isabound{c}\ {\isasymlongrightarrow}\ {\isacharparenleft}{\kern0pt}{\isasymforall}\isabound{i}{\isasymin}\isaconst{subf{\isacharunderscore}{\kern0pt}vdom}\ \isabound{f}{\isachardot}{\kern0pt}\ \isavar{entails}\ {\isasymemptyset}\ {\isacharparenleft}{\kern0pt}\isavar{trmNat}\ {\isacharparenleft}{\kern0pt}\isabound{f}\ \isabound{i}{\isacharparenright}{\kern0pt}{\isacharparenright}{\kern0pt}{\isacharparenright}{\kern0pt}\ {\isasymlongrightarrow}\ \isavar{entails}\ {\isacharparenleft}{\kern0pt}\isabound{f}\ {\isasymdownharpoonleft}\ \isabound{{\isasymGamma}}{\isacharparenright}{\kern0pt}\ {\isacharparenleft}{\kern0pt}\isabound{f}\ {\isasymdownharpoonleft}\ \isabound{c}{\isacharparenright}{\kern0pt}}%
}%
\SNIP{Hybrids-Paper-Statements:thm:ca-nat-suc-ne0-def-0}{%
\isakeywordONE{thm}\isamarkupfalse%
\ ca{\isacharunderscore}{\kern0pt}nat{\isacharunderscore}{\kern0pt}suc{\isacharunderscore}{\kern0pt}ne{\isadigit{0}}{\isacharunderscore}{\kern0pt}def%
\isanewline%
}%
\SNIP{Hybrids-Paper-Statements:thm:ca-nat-suc-ne0-def-1}{%
\isa{\isaconst{ca{\isacharunderscore}{\kern0pt}nat{\isacharunderscore}{\kern0pt}suc{\isacharunderscore}{\kern0pt}ne{\isadigit{0}}}\ \isavar{entails}\ \isavar{trmNe}\ \isavar{trm{\isadigit{0}}{\isachardot}{\kern0pt}{\isadigit{0}}}\ \isavar{trmSuc}\ {\isasymequiv}\ {\isasymforall}\isabound{{\isasymGamma}}\ \isabound{a}{\isachardot}{\kern0pt}\ \isavar{entails}\ \isabound{{\isasymGamma}}\ {\isacharparenleft}{\kern0pt}\isavar{trmNe}\ {\isacharparenleft}{\kern0pt}\isavar{trmSuc}\ \isabound{a}{\isacharparenright}{\kern0pt}\ \isavar{trm{\isadigit{0}}{\isachardot}{\kern0pt}{\isadigit{0}}}{\isacharparenright}{\kern0pt}}%
}%
\SNIP{Hybrids-Paper-Statements:thm:ga-nat-suc-ne0-def-0}{%
\isakeywordONE{thm}\isamarkupfalse%
\ ga{\isacharunderscore}{\kern0pt}nat{\isacharunderscore}{\kern0pt}suc{\isacharunderscore}{\kern0pt}ne{\isadigit{0}}{\isacharunderscore}{\kern0pt}def%
\isanewline%
}%
\SNIP{Hybrids-Paper-Statements:thm:ga-nat-suc-ne0-def-1}{%
\isa{\isaconst{ga{\isacharunderscore}{\kern0pt}nat{\isacharunderscore}{\kern0pt}suc{\isacharunderscore}{\kern0pt}ne{\isadigit{0}}}\ \isavar{entails}\ \isavar{trm{\isadigit{0}}{\isachardot}{\kern0pt}{\isadigit{0}}}\ \isavar{trmSuc}\ \isavar{trmNat}\ \isavar{trmNe}\ {\isasymequiv}\ {\isasymforall}\isabound{{\isasymGamma}}\ \isabound{a}{\isachardot}{\kern0pt}\ \isavar{entails}\ \isabound{{\isasymGamma}}\ {\isacharparenleft}{\kern0pt}\isavar{trmNat}\ \isabound{a}{\isacharparenright}{\kern0pt}\ {\isasymlongrightarrow}\ \isavar{entails}\ \isabound{{\isasymGamma}}\ {\isacharparenleft}{\kern0pt}\isavar{trmNe}\ {\isacharparenleft}{\kern0pt}\isavar{trmSuc}\ \isabound{a}{\isacharparenright}{\kern0pt}\ \isavar{trm{\isadigit{0}}{\isachardot}{\kern0pt}{\isadigit{0}}}{\isacharparenright}{\kern0pt}}%
}%
\SNIP{Hybrids-Paper-Statements:thm:nat-axioms-rules-def-0}{%
\isakeywordONE{thm}\isamarkupfalse%
\ nat{\isacharunderscore}{\kern0pt}axioms{\isacharunderscore}{\kern0pt}rules{\isacharunderscore}{\kern0pt}def%
\isanewline%
}%
\SNIP{Hybrids-Paper-Statements:thm:nat-axioms-rules-def-1}{%
\isa{\isaconst{nat{\isacharunderscore}{\kern0pt}axioms{\isacharunderscore}{\kern0pt}rules}\ \isavar{entails}\ \isavar{trmImp}\ \isavar{trmEq}\ \isavar{trmNe}\ \isavar{trm{\isadigit{0}}{\isachardot}{\kern0pt}{\isadigit{0}}}\ \isavar{trmSuc}\ \isavar{wff}\ {\isasymequiv}\ {\isacharparenleft}{\kern0pt}{\isacharparenleft}{\kern0pt}\isaconst{nat{\isacharunderscore}{\kern0pt}axioms}\ \isavar{entails}\ \isavar{trmImp}\ \isavar{trmEq}\ \isavar{trmNe}\ \isavar{trm{\isadigit{0}}{\isachardot}{\kern0pt}{\isadigit{0}}}\ \isavar{trmSuc}\ {\isasymand}\ \isaconst{entails{\isacharunderscore}{\kern0pt}subm}\ \isavar{entails}{\isacharparenright}{\kern0pt}\ {\isasymand}\ \isaconst{trm{\isacharunderscore}{\kern0pt}imp{\isacharunderscore}{\kern0pt}subm}\ \isavar{trmImp}\ {\isasymand}\ \isaconst{trm{\isacharunderscore}{\kern0pt}eq{\isacharunderscore}{\kern0pt}subm}\ \isavar{trmEq}{\isacharparenright}{\kern0pt}\ {\isasymand}\ {\isacharparenleft}{\kern0pt}\isaconst{trm{\isacharunderscore}{\kern0pt}ne{\isacharunderscore}{\kern0pt}subm}\ \isavar{trmNe}\ {\isasymand}\ \isaconst{trm{\isacharunderscore}{\kern0pt}nat{\isacharunderscore}{\kern0pt}cons{\isacharunderscore}{\kern0pt}subm}\ \isavar{trm{\isadigit{0}}{\isachardot}{\kern0pt}{\isadigit{0}}}\ \isavar{trmSuc}{\isacharparenright}{\kern0pt}\ {\isasymand}\ \isaconst{ir{\isacharunderscore}{\kern0pt}struct}\ \isavar{wff}\ \isavar{entails}\ {\isasymand}\ \isaconst{cl{\isacharunderscore}{\kern0pt}imp}\ \isavar{entails}\ \isavar{trmImp}}%
}%
\SNIP{Hybrids-Paper-Statements:thm:gmsa-xpi-def-0}{%
\isakeywordONE{thm}\isamarkupfalse%
\ gmsa{\isacharunderscore}{\kern0pt}xpi{\isacharunderscore}{\kern0pt}def%
\isanewline%
}%
\SNIP{Hybrids-Paper-Statements:thm:gmsa-xpi-def-1}{%
\isa{\isaconst{gmsa{\isacharunderscore}{\kern0pt}xpi}\ \isavar{sC}\ \isavar{sT}\ \isavar{sTE}\ \isavar{sE}\ \isavar{sEE}\ \isavar{sExt}\ \isavar{sEmp}\ \isavar{stT}\ \isavar{stO}\ \isavar{sVr}\ \isavar{jsT}\ \isavar{jsO}\ \isavar{jV}\ \isavar{jlT}\ \isavar{jlO}\ \isavar{jiT}\ \isavar{jiO}\ \isavar{ji{\isadigit{2}}O}\ \isavar{eT}\ \isavar{eO}\ \isavar{jPi}\ \isavar{jLam}\ \isavar{jApp}\ \isavar{tPi}\ \isavar{tLam}\ \isavar{tApp}\ {\isasymequiv}\ \isaconst{gms{\isacharunderscore}{\kern0pt}psig}\ \isavar{sC}\ \isavar{sT}\ \isavar{sTE}\ \isavar{sE}\ \isavar{sEE}\ \isavar{sExt}\ \isavar{sEmp}\ \isavar{stT}\ \isavar{stO}\ \isavar{sVr}\ \isavar{jsT}\ \isavar{jsO}\ \isavar{jV}\ \isavar{jlT}\ \isavar{jlO}\ \isavar{jiT}\ \isavar{jiO}\ \isavar{ji{\isadigit{2}}O}\ \isavar{eT}\ \isavar{eO}\ {\isasymand}\ \isaconst{gmsa{\isacharunderscore}{\kern0pt}xpi{\isacharunderscore}{\kern0pt}axioms}\ \isavar{sT}\ \isavar{sTE}\ \isavar{sE}\ \isavar{sEE}\ \isavar{sExt}\ \isavar{stT}\ \isavar{stO}\ \isavar{sVr}\ \isavar{eT}\ \isavar{eO}\ \isavar{jPi}\ \isavar{jLam}\ \isavar{jApp}\ \isavar{tPi}\ \isavar{tLam}\ \isavar{tApp}}%
}%
\SNIP{Hybrids-Paper-Statements:thm:gmsa-xpi-axioms-def-0}{%
\isakeywordONE{thm}\isamarkupfalse%
\ gmsa{\isacharunderscore}{\kern0pt}xpi{\isacharunderscore}{\kern0pt}axioms{\isacharunderscore}{\kern0pt}def%
\isanewline%
}%
\SNIP{Hybrids-Paper-Statements:thm:gmsa-xpi-axioms-def-1}{%
\isa{\isaconst{gmsa{\isacharunderscore}{\kern0pt}xpi{\isacharunderscore}{\kern0pt}axioms}\ \isavar{sT}\ \isavar{sTE}\ \isavar{sE}\ \isavar{sEE}\ \isavar{sExt}\ \isavar{stT}\ \isavar{stO}\ \isavar{sVr}\ \isavar{eT}\ \isavar{eO}\ \isavar{jPi}\ \isavar{jLam}\ \isavar{jApp}\ \isavar{tPi}\ \isavar{tLam}\ \isavar{tApp}\ {\isasymequiv}\ {\isacharparenleft}{\kern0pt}{\isacharparenleft}{\kern0pt}{\isacharparenleft}{\kern0pt}{\isasymforall}\isabound{A}\ \isabound{B}{\isachardot}{\kern0pt}\ \isavar{eT}\ {\isacharparenleft}{\kern0pt}\isavar{jPi}\ \isabound{A}\ \isabound{B}{\isacharparenright}{\kern0pt}\ {\isacharequal}{\kern0pt}\ \isavar{tPi}\ {\isacharparenleft}{\kern0pt}\isavar{eT}\ \isabound{A}{\isacharparenright}{\kern0pt}\ {\isacharparenleft}{\kern0pt}\isavar{eT}\ \isabound{B}{\isacharparenright}{\kern0pt}{\isacharparenright}{\kern0pt}\ {\isasymand}\ {\isacharparenleft}{\kern0pt}{\isasymforall}\isabound{A}\ \isabound{b}{\isachardot}{\kern0pt}\ \isavar{eO}\ {\isacharparenleft}{\kern0pt}\isavar{jLam}\ \isabound{A}\ \isabound{b}{\isacharparenright}{\kern0pt}\ {\isacharequal}{\kern0pt}\ \isavar{tLam}\ {\isacharparenleft}{\kern0pt}\isavar{eT}\ \isabound{A}{\isacharparenright}{\kern0pt}\ {\isacharparenleft}{\kern0pt}\isavar{eO}\ \isabound{b}{\isacharparenright}{\kern0pt}{\isacharparenright}{\kern0pt}\ {\isasymand}\ {\isacharparenleft}{\kern0pt}{\isasymforall}\isabound{a{\isadigit{1}}}\ \isabound{a{\isadigit{2}}}{\isachardot}{\kern0pt}\ \isavar{eO}\ {\isacharparenleft}{\kern0pt}\isavar{jApp}\ \isabound{a{\isadigit{1}}}\ \isabound{a{\isadigit{2}}}{\isacharparenright}{\kern0pt}\ {\isacharequal}{\kern0pt}\ \isavar{tApp}\ {\isacharparenleft}{\kern0pt}\isavar{eO}\ \isabound{a{\isadigit{1}}}{\isacharparenright}{\kern0pt}\ {\isacharparenleft}{\kern0pt}\isavar{eO}\ \isabound{a{\isadigit{2}}}{\isacharparenright}{\kern0pt}{\isacharparenright}{\kern0pt}{\isacharparenright}{\kern0pt}\ {\isasymand}\ {\isacharparenleft}{\kern0pt}{\isacharparenleft}{\kern0pt}{\isasymforall}\isabound{{\isasymtau}}\ \isabound{X}\ \isabound{Y}{\isachardot}{\kern0pt}\ \isavar{stT}\ \isabound{{\isasymtau}}\ {\isacharparenleft}{\kern0pt}\isavar{tPi}\ \isabound{X}\ \isabound{Y}{\isacharparenright}{\kern0pt}\ {\isacharequal}{\kern0pt}\ \isavar{tPi}\ {\isacharparenleft}{\kern0pt}\isavar{stT}\ \isabound{{\isasymtau}}\ \isabound{X}{\isacharparenright}{\kern0pt}\ {\isacharparenleft}{\kern0pt}\isavar{stT}\ {\isacharparenleft}{\kern0pt}\isaconst{gms{\isacharunderscore}{\kern0pt}tgt{\isachardot}{\kern0pt}gms{\isacharunderscore}{\kern0pt}sup}\ \isavar{stO}\ \isavar{sVr}\ \isabound{{\isasymtau}}{\isacharparenright}{\kern0pt}\ \isabound{Y}{\isacharparenright}{\kern0pt}{\isacharparenright}{\kern0pt}\ {\isasymand}\ {\isacharparenleft}{\kern0pt}{\isasymforall}\isabound{{\isasymtau}}\ \isabound{X}\ \isabound{y}{\isachardot}{\kern0pt}\ \isavar{stO}\ \isabound{{\isasymtau}}\ {\isacharparenleft}{\kern0pt}\isavar{tLam}\ \isabound{X}\ \isabound{y}{\isacharparenright}{\kern0pt}\ {\isacharequal}{\kern0pt}\ \isavar{tLam}\ {\isacharparenleft}{\kern0pt}\isavar{stT}\ \isabound{{\isasymtau}}\ \isabound{X}{\isacharparenright}{\kern0pt}\ {\isacharparenleft}{\kern0pt}\isavar{stO}\ {\isacharparenleft}{\kern0pt}\isaconst{gms{\isacharunderscore}{\kern0pt}tgt{\isachardot}{\kern0pt}gms{\isacharunderscore}{\kern0pt}sup}\ \isavar{stO}\ \isavar{sVr}\ \isabound{{\isasymtau}}{\isacharparenright}{\kern0pt}\ \isabound{y}{\isacharparenright}{\kern0pt}{\isacharparenright}{\kern0pt}{\isacharparenright}{\kern0pt}\ {\isasymand}\ {\isacharparenleft}{\kern0pt}{\isasymforall}\isabound{{\isasymtau}}\ \isabound{w}\ \isabound{x}{\isachardot}{\kern0pt}\ \isavar{stO}\ \isabound{{\isasymtau}}\ {\isacharparenleft}{\kern0pt}\isavar{tApp}\ \isabound{w}\ \isabound{x}{\isacharparenright}{\kern0pt}\ {\isacharequal}{\kern0pt}\ \isavar{tApp}\ {\isacharparenleft}{\kern0pt}\isavar{stO}\ \isabound{{\isasymtau}}\ \isabound{w}{\isacharparenright}{\kern0pt}\ {\isacharparenleft}{\kern0pt}\isavar{stO}\ \isabound{{\isasymtau}}\ \isabound{x}{\isacharparenright}{\kern0pt}{\isacharparenright}{\kern0pt}\ {\isasymand}\ {\isacharparenleft}{\kern0pt}{\isasymforall}\isabound{{\isasymDelta}}\ \isabound{X}\ \isabound{Y}{\isachardot}{\kern0pt}\ \isavar{sT}\ \isabound{{\isasymDelta}}\ \isabound{X}\ {\isasymlongrightarrow}\ \isavar{sT}\ {\isacharparenleft}{\kern0pt}\isavar{sExt}\ \isabound{X}\ \isabound{{\isasymDelta}}{\isacharparenright}{\kern0pt}\ \isabound{Y}\ {\isasymlongrightarrow}\ \isavar{sT}\ \isabound{{\isasymDelta}}\ {\isacharparenleft}{\kern0pt}\isavar{tPi}\ \isabound{X}\ \isabound{Y}{\isacharparenright}{\kern0pt}{\isacharparenright}{\kern0pt}{\isacharparenright}{\kern0pt}\ {\isasymand}\ {\isacharparenleft}{\kern0pt}{\isacharparenleft}{\kern0pt}{\isasymforall}\isabound{{\isasymDelta}}\ \isabound{X}\ \isabound{X{\isacharprime}{\kern0pt}}\ \isabound{Y}\ \isabound{Y{\isacharprime}{\kern0pt}}{\isachardot}{\kern0pt}\ \isavar{sTE}\ \isabound{{\isasymDelta}}\ \isabound{X}\ \isabound{X{\isacharprime}{\kern0pt}}\ {\isasymlongrightarrow}\ \isavar{sTE}\ {\isacharparenleft}{\kern0pt}\isavar{sExt}\ \isabound{X}\ \isabound{{\isasymDelta}}{\isacharparenright}{\kern0pt}\ \isabound{Y}\ \isabound{Y{\isacharprime}{\kern0pt}}\ {\isasymlongrightarrow}\ \isavar{sTE}\ \isabound{{\isasymDelta}}\ {\isacharparenleft}{\kern0pt}\isavar{tPi}\ \isabound{X}\ \isabound{Y}{\isacharparenright}{\kern0pt}\ {\isacharparenleft}{\kern0pt}\isavar{tPi}\ \isabound{X{\isacharprime}{\kern0pt}}\ \isabound{Y{\isacharprime}{\kern0pt}}{\isacharparenright}{\kern0pt}{\isacharparenright}{\kern0pt}\ {\isasymand}\ {\isacharparenleft}{\kern0pt}{\isasymforall}\isabound{X}\ \isabound{{\isasymDelta}}\ \isabound{y}\ \isabound{Y}{\isachardot}{\kern0pt}\ \isavar{sE}\ {\isacharparenleft}{\kern0pt}\isavar{sExt}\ \isabound{X}\ \isabound{{\isasymDelta}}{\isacharparenright}{\kern0pt}\ \isabound{y}\ \isabound{Y}\ {\isasymlongrightarrow}\ \isavar{sT}\ \isabound{{\isasymDelta}}\ {\isacharparenleft}{\kern0pt}\isavar{tPi}\ \isabound{X}\ \isabound{Y}{\isacharparenright}{\kern0pt}\ {\isasymlongrightarrow}\ \isavar{sE}\ \isabound{{\isasymDelta}}\ {\isacharparenleft}{\kern0pt}\isavar{tLam}\ \isabound{X}\ \isabound{y}{\isacharparenright}{\kern0pt}\ {\isacharparenleft}{\kern0pt}\isavar{tPi}\ \isabound{X}\ \isabound{Y}{\isacharparenright}{\kern0pt}{\isacharparenright}{\kern0pt}\ {\isasymand}\ {\isacharparenleft}{\kern0pt}{\isasymforall}\isabound{X}\ \isabound{{\isasymDelta}}\ \isabound{y}\ \isabound{y{\isacharprime}{\kern0pt}}\ \isabound{Y}\ \isabound{X{\isacharprime}{\kern0pt}}{\isachardot}{\kern0pt}\ \isavar{sEE}\ {\isacharparenleft}{\kern0pt}\isavar{sExt}\ \isabound{X}\ \isabound{{\isasymDelta}}{\isacharparenright}{\kern0pt}\ \isabound{y}\ \isabound{y{\isacharprime}{\kern0pt}}\ \isabound{Y}\ {\isasymlongrightarrow}\ \isavar{sTE}\ \isabound{{\isasymDelta}}\ \isabound{X}\ \isabound{X{\isacharprime}{\kern0pt}}\ {\isasymlongrightarrow}\ \isavar{sT}\ \isabound{{\isasymDelta}}\ {\isacharparenleft}{\kern0pt}\isavar{tPi}\ \isabound{X}\ \isabound{Y}{\isacharparenright}{\kern0pt}\ {\isasymlongrightarrow}\ \isavar{sEE}\ \isabound{{\isasymDelta}}\ {\isacharparenleft}{\kern0pt}\isavar{tLam}\ \isabound{X}\ \isabound{y}{\isacharparenright}{\kern0pt}\ {\isacharparenleft}{\kern0pt}\isavar{tLam}\ \isabound{X{\isacharprime}{\kern0pt}}\ \isabound{y{\isacharprime}{\kern0pt}}{\isacharparenright}{\kern0pt}\ {\isacharparenleft}{\kern0pt}\isavar{tPi}\ \isabound{X}\ \isabound{Y}{\isacharparenright}{\kern0pt}{\isacharparenright}{\kern0pt}{\isacharparenright}{\kern0pt}\ {\isasymand}\ {\isacharparenleft}{\kern0pt}{\isacharparenleft}{\kern0pt}{\isasymforall}\isabound{{\isasymDelta}}\ \isabound{w}\ \isabound{X}\ \isabound{Y}\ \isabound{x}{\isachardot}{\kern0pt}\ \isavar{sE}\ \isabound{{\isasymDelta}}\ \isabound{w}\ {\isacharparenleft}{\kern0pt}\isavar{tPi}\ \isabound{X}\ \isabound{Y}{\isacharparenright}{\kern0pt}\ {\isasymlongrightarrow}\ \isavar{sE}\ \isabound{{\isasymDelta}}\ \isabound{x}\ \isabound{X}\ {\isasymlongrightarrow}\ \isavar{sT}\ \isabound{{\isasymDelta}}\ {\isacharparenleft}{\kern0pt}\isavar{stT}\ {\isacharparenleft}{\kern0pt}\isaconst{case{\isacharunderscore}{\kern0pt}nat}\ \isabound{x}\ \isavar{sVr}{\isacharparenright}{\kern0pt}\ \isabound{Y}{\isacharparenright}{\kern0pt}\ {\isasymlongrightarrow}\ \isavar{sE}\ \isabound{{\isasymDelta}}\ {\isacharparenleft}{\kern0pt}\isavar{tApp}\ \isabound{w}\ \isabound{x}{\isacharparenright}{\kern0pt}\ {\isacharparenleft}{\kern0pt}\isavar{stT}\ {\isacharparenleft}{\kern0pt}\isaconst{case{\isacharunderscore}{\kern0pt}nat}\ \isabound{x}\ \isavar{sVr}{\isacharparenright}{\kern0pt}\ \isabound{Y}{\isacharparenright}{\kern0pt}{\isacharparenright}{\kern0pt}\ {\isasymand}\ {\isacharparenleft}{\kern0pt}{\isasymforall}\isabound{{\isasymDelta}}\ \isabound{w}\ \isabound{w{\isacharprime}{\kern0pt}}\ \isabound{X}\ \isabound{Y}\ \isabound{x}\ \isabound{x{\isacharprime}{\kern0pt}}{\isachardot}{\kern0pt}\ \isavar{sEE}\ \isabound{{\isasymDelta}}\ \isabound{w}\ \isabound{w{\isacharprime}{\kern0pt}}\ {\isacharparenleft}{\kern0pt}\isavar{tPi}\ \isabound{X}\ \isabound{Y}{\isacharparenright}{\kern0pt}\ {\isasymlongrightarrow}\ \isavar{sEE}\ \isabound{{\isasymDelta}}\ \isabound{x}\ \isabound{x{\isacharprime}{\kern0pt}}\ \isabound{X}\ {\isasymlongrightarrow}\ \isavar{sT}\ \isabound{{\isasymDelta}}\ {\isacharparenleft}{\kern0pt}\isavar{stT}\ {\isacharparenleft}{\kern0pt}\isaconst{case{\isacharunderscore}{\kern0pt}nat}\ \isabound{x}\ \isavar{sVr}{\isacharparenright}{\kern0pt}\ \isabound{Y}{\isacharparenright}{\kern0pt}\ {\isasymlongrightarrow}\ \isavar{sEE}\ \isabound{{\isasymDelta}}\ {\isacharparenleft}{\kern0pt}\isavar{tApp}\ \isabound{w}\ \isabound{x}{\isacharparenright}{\kern0pt}\ {\isacharparenleft}{\kern0pt}\isavar{tApp}\ \isabound{w{\isacharprime}{\kern0pt}}\ \isabound{x{\isacharprime}{\kern0pt}}{\isacharparenright}{\kern0pt}\ {\isacharparenleft}{\kern0pt}\isavar{stT}\ {\isacharparenleft}{\kern0pt}\isaconst{case{\isacharunderscore}{\kern0pt}nat}\ \isabound{x}\ \isavar{sVr}{\isacharparenright}{\kern0pt}\ \isabound{Y}{\isacharparenright}{\kern0pt}{\isacharparenright}{\kern0pt}{\isacharparenright}{\kern0pt}\ {\isasymand}\ {\isacharparenleft}{\kern0pt}{\isasymforall}\isabound{{\isasymDelta}}\ \isabound{x}\ \isabound{X}\ \isabound{y}\ \isabound{Y}{\isachardot}{\kern0pt}\ \isavar{sE}\ \isabound{{\isasymDelta}}\ \isabound{x}\ \isabound{X}\ {\isasymlongrightarrow}\ \isavar{sE}\ {\isacharparenleft}{\kern0pt}\isavar{sExt}\ \isabound{X}\ \isabound{{\isasymDelta}}{\isacharparenright}{\kern0pt}\ \isabound{y}\ \isabound{Y}\ {\isasymlongrightarrow}\ \isavar{sT}\ \isabound{{\isasymDelta}}\ {\isacharparenleft}{\kern0pt}\isavar{stT}\ {\isacharparenleft}{\kern0pt}\isaconst{case{\isacharunderscore}{\kern0pt}nat}\ \isabound{x}\ \isavar{sVr}{\isacharparenright}{\kern0pt}\ \isabound{Y}{\isacharparenright}{\kern0pt}\ {\isasymlongrightarrow}\ \isavar{sEE}\ \isabound{{\isasymDelta}}\ {\isacharparenleft}{\kern0pt}\isavar{tApp}\ {\isacharparenleft}{\kern0pt}\isavar{tLam}\ \isabound{X}\ \isabound{y}{\isacharparenright}{\kern0pt}\ \isabound{x}{\isacharparenright}{\kern0pt}\ {\isacharparenleft}{\kern0pt}\isavar{stO}\ {\isacharparenleft}{\kern0pt}\isaconst{case{\isacharunderscore}{\kern0pt}nat}\ \isabound{x}\ \isavar{sVr}{\isacharparenright}{\kern0pt}\ \isabound{y}{\isacharparenright}{\kern0pt}\ {\isacharparenleft}{\kern0pt}\isavar{stT}\ {\isacharparenleft}{\kern0pt}\isaconst{case{\isacharunderscore}{\kern0pt}nat}\ \isabound{x}\ \isavar{sVr}{\isacharparenright}{\kern0pt}\ \isabound{Y}{\isacharparenright}{\kern0pt}{\isacharparenright}{\kern0pt}\ {\isasymand}\ {\isacharparenleft}{\kern0pt}{\isasymforall}\isabound{{\isasymDelta}}\ \isabound{w}\ \isabound{X}\ \isabound{Y}{\isachardot}{\kern0pt}\ \isavar{sE}\ \isabound{{\isasymDelta}}\ \isabound{w}\ {\isacharparenleft}{\kern0pt}\isavar{tPi}\ \isabound{X}\ \isabound{Y}{\isacharparenright}{\kern0pt}\ {\isasymlongrightarrow}\ \isavar{sT}\ \isabound{{\isasymDelta}}\ {\isacharparenleft}{\kern0pt}\isavar{tPi}\ \isabound{X}\ \isabound{Y}{\isacharparenright}{\kern0pt}\ {\isasymlongrightarrow}\ \isavar{sEE}\ \isabound{{\isasymDelta}}\ {\isacharparenleft}{\kern0pt}\isavar{tLam}\ \isabound{X}\ {\isacharparenleft}{\kern0pt}\isavar{tApp}\ {\isacharparenleft}{\kern0pt}\isavar{stO}\ {\isacharparenleft}{\kern0pt}{\isasymlambda}\isabound{j}{\isachardot}{\kern0pt}\ \isavar{sVr}\ {\isacharparenleft}{\kern0pt}\isaconst{Suc}\ \isabound{j}{\isacharparenright}{\kern0pt}{\isacharparenright}{\kern0pt}\ \isabound{w}{\isacharparenright}{\kern0pt}\ {\isacharparenleft}{\kern0pt}\isavar{sVr}\ {\isadigit{0}}{\isacharparenright}{\kern0pt}{\isacharparenright}{\kern0pt}{\isacharparenright}{\kern0pt}\ \isabound{w}\ {\isacharparenleft}{\kern0pt}\isavar{tPi}\ \isabound{X}\ \isabound{Y}{\isacharparenright}{\kern0pt}{\isacharparenright}{\kern0pt}}%
}%
\SNIP{Hybrids-Paper-Statements:thm:zf-model-core-def-0}{%
\isakeywordONE{thm}\isamarkupfalse%
\ zf{\isacharunderscore}{\kern0pt}model{\isacharunderscore}{\kern0pt}core{\isacharunderscore}{\kern0pt}def%
\isanewline%
}%
\SNIP{Hybrids-Paper-Statements:thm:zf-model-core-def-1}{%
\isa{\isaconst{zf{\isacharunderscore}{\kern0pt}model{\isacharunderscore}{\kern0pt}core}\ \isavar{mem}\ \isavar{memp}\ \isavar{mpair}\ \isavar{muni}\ \isavar{mpow}\ \isavar{mrep}\ \isavar{msep}\ \isavar{mch}\ {\isasymequiv}\ {\isacharparenleft}{\kern0pt}{\isacharparenleft}{\kern0pt}\isaconst{zm{\isacharunderscore}{\kern0pt}base}\ \isavar{mem}\ {\isasymand}\ \isaconst{zm{\isacharunderscore}{\kern0pt}empty}\ \isavar{mem}\ \isavar{memp}{\isacharparenright}{\kern0pt}\ {\isasymand}\ \isaconst{zm{\isacharunderscore}{\kern0pt}pair}\ \isavar{mem}\ \isavar{mpair}\ {\isasymand}\ \isaconst{zm{\isacharunderscore}{\kern0pt}union}\ \isavar{mem}\ \isavar{muni}{\isacharparenright}{\kern0pt}\ {\isasymand}\ {\isacharparenleft}{\kern0pt}\isaconst{zm{\isacharunderscore}{\kern0pt}pow}\ \isavar{mem}\ \isavar{mpow}\ {\isasymand}\ \isaconst{zm{\isacharunderscore}{\kern0pt}rep}\ \isavar{mem}\ \isavar{mrep}{\isacharparenright}{\kern0pt}\ {\isasymand}\ \isaconst{zm{\isacharunderscore}{\kern0pt}sep}\ \isavar{mem}\ \isavar{msep}\ {\isasymand}\ \isaconst{zm{\isacharunderscore}{\kern0pt}choice}\ \isavar{mch}}%
}%
\SNIP{Hybrids-Paper-Statements:context:gcalc-ati+3-0}{%
\isakeywordONE{context}\isamarkupfalse%
\ gcalc{\isacharunderscore}{\kern0pt}ati%
}%
\SNIP{Hybrids-Paper-Statements:thm:ati-cert-unsound+1-0}{%
\isakeywordONE{thm}\isamarkupfalse%
\ ati{\isacharunderscore}{\kern0pt}cert{\isacharunderscore}{\kern0pt}unsound%
\isanewline%
}%
\SNIP{Hybrids-Paper-Statements:thm:ati-cert-unsound+1-1}{%
\isa{{\isasymlbrakk}\isaconst{gcalc{\isacharunderscore}{\kern0pt}ati}\ \isavar{ent}{\isacharsemicolon}{\kern0pt}\ {\isasymAnd}\isabound{x}{\isachardot}{\kern0pt}\ \isavar{ent}\ {\isasymemptyset}\ {\isacharparenleft}{\kern0pt}\isaconst{rga{\isachardot}{\kern0pt}ouniv}\ \isabound{x}{\isacharparenright}{\kern0pt}\ {\isasymLongrightarrow}\ \isabound{x}\ {\isasymin}\ {\isacharminus}{\kern0pt}\ \isaconst{diagK}{\isacharsemicolon}{\kern0pt}\ \isaconst{renp}\ {\isacharparenleft}{\kern0pt}{\isasymlambda}\isabound{x}{\isachardot}{\kern0pt}\ \isavar{ent}\ {\isasymemptyset}\ {\isacharparenleft}{\kern0pt}\isaconst{rga{\isachardot}{\kern0pt}ouniv}\ \isabound{x}{\isacharparenright}{\kern0pt}{\isacharparenright}{\kern0pt}{\isacharsemicolon}{\kern0pt}\ {\isasymAnd}\isabound{w}{\isachardot}{\kern0pt}\ \isavar{Tr}\ {\isacharparenleft}{\kern0pt}\isactrlbold A\ \isactrlbold {\isasymcdot}\ \isabound{w}{\isacharparenright}{\kern0pt}\ {\isasymLongrightarrow}\ \isavar{ent}\ {\isacharbraceleft}{\kern0pt}{\isacharbar}{\kern0pt}\isactrlbold v\isactrlsub {\isadigit{0}}\ \isactrlbold N{\isacharbar}{\kern0pt}{\isacharbraceright}{\kern0pt}\ {\isacharparenleft}{\kern0pt}{\isacharparenleft}{\kern0pt}{\isasymupharpoonleft}\isabound{w}{\isacharparenright}{\kern0pt}\ \isactrlbold {\isasymcdot}\ \isactrlbold v\isactrlsub {\isadigit{0}}{\isacharparenright}{\kern0pt}{\isacharsemicolon}{\kern0pt}\ {\isasymAnd}\isabound{w}{\isachardot}{\kern0pt}\ \isavar{Fa}\ {\isacharparenleft}{\kern0pt}\isactrlbold A\ \isactrlbold {\isasymcdot}\ \isabound{w}{\isacharparenright}{\kern0pt}\ {\isasymLongrightarrow}\ {\isasymexists}\isabound{n}{\isachardot}{\kern0pt}\ \isavar{Fa}\ {\isacharparenleft}{\kern0pt}\isabound{w}\ \isactrlbold {\isasymcdot}\ {\isacharparenleft}{\kern0pt}\isactrlbold n\isabound{n}{\isacharparenright}{\kern0pt}{\isacharparenright}{\kern0pt}{\isacharsemicolon}{\kern0pt}\ {\isasymAnd}\isabound{a}\ \isabound{b}{\isachardot}{\kern0pt}\ \isavar{Tr}\ {\isacharparenleft}{\kern0pt}\isabound{a}\ \isactrlbold {\isasymor}\ \isabound{b}{\isacharparenright}{\kern0pt}\ {\isasymLongrightarrow}\ \isavar{Tr}\ \isabound{a}\ {\isasymor}\ \isavar{Tr}\ \isabound{b}{\isacharsemicolon}{\kern0pt}\ {\isasymAnd}\isabound{a}{\isachardot}{\kern0pt}\ \isavar{Tr}\ {\isacharparenleft}{\kern0pt}\isactrlbold {\isasymnot}\isabound{a}{\isacharparenright}{\kern0pt}\ {\isasymLongrightarrow}\ \isavar{Fa}\ \isabound{a}{\isacharsemicolon}{\kern0pt}\ {\isasymAnd}\isabound{t}{\isachardot}{\kern0pt}\ \isavar{Fa}\ \isabound{t}\ {\isasymLongrightarrow}\ {\isasymnot}\ \isavar{Tr}\ \isabound{t}{\isacharsemicolon}{\kern0pt}\ {\isasymAnd}\isabound{c}{\isachardot}{\kern0pt}\ \isaconst{prf{\isacharunderscore}{\kern0pt}derives{\isachardot}{\kern0pt}entails}\ \isaconst{rga{\isachardot}{\kern0pt}derives}\ {\isasymemptyset}\ \isabound{c}\ {\isasymLongrightarrow}\ \isavar{Tr}\ \isabound{c}{\isasymrbrakk}\ {\isasymLongrightarrow}\ {\isasymexists}\isabound{x}{\isachardot}{\kern0pt}\ \isabound{x}\ {\isasymin}\ {\isacharminus}{\kern0pt}\ \isaconst{diagK}\ {\isasymand}\ \isavar{ent}\ {\isasymemptyset}\ {\isacharparenleft}{\kern0pt}\isactrlbold A\ \isactrlbold {\isasymcdot}\ \isaconst{rga{\isachardot}{\kern0pt}ofam}\ \isabound{x}\ \isactrlbold B{\isacharparenright}{\kern0pt}\ {\isasymand}\ {\isasymnot}\ \isavar{Tr}\ {\isacharparenleft}{\kern0pt}\isactrlbold A\ \isactrlbold {\isasymcdot}\ \isaconst{rga{\isachardot}{\kern0pt}ofam}\ \isabound{x}\ \isactrlbold B{\isacharparenright}{\kern0pt}}%
}%
\SNIP{Hybrids-Paper-Statements:thm:gz-zf-embed-hf+1-0}{%
\isakeywordONE{thm}\isamarkupfalse%
\ gz{\isacharunderscore}{\kern0pt}zf{\isacharunderscore}{\kern0pt}embed{\isacharunderscore}{\kern0pt}hf%
\isanewline%
}%
\SNIP{Hybrids-Paper-Statements:thm:gz-zf-embed-hf+1-1}{%
\isa{{\isasymlbrakk}\isaconst{gcalc{\isacharunderscore}{\kern0pt}ati}\ \isavar{ent}{\isacharsemicolon}{\kern0pt}\ \isaconst{prf{\isacharunderscore}{\kern0pt}derives{\isachardot}{\kern0pt}valid}\ {\isacharparenleft}{\kern0pt}\isaconst{gz{\isacharunderscore}{\kern0pt}zder}\ {\isacharparenleft}{\kern0pt}{\isasymlambda}{\isacharunderscore}{\kern0pt}{\isachardot}{\kern0pt}\ \isaconst{True}{\isacharparenright}{\kern0pt}\ {\isacharparenleft}{\kern0pt}{\isasymlambda}\isabound{c}{\isachardot}{\kern0pt}\ \isabound{c}\ {\isasymnoteq}\ \isaconst{zf{\isacharunderscore}{\kern0pt}syntax{\isachardot}{\kern0pt}zf{\isacharunderscore}{\kern0pt}inf}\ {\isasymlbrace}\isaconst{roNot}{\isasymrbrace}\ {\isasymlbrace}\isaconst{roOr}{\isasymrbrace}\ {\isasymlbrace}\isaconst{roEq}{\isasymrbrace}\ {\isadigit{1}}{\isadigit{0}}\ {\isadigit{1}}{\isadigit{1}}{\isacharparenright}{\kern0pt}\ \isavar{wac}{\isacharparenright}{\kern0pt}\ \isavar{P}{\isacharsemicolon}{\kern0pt}\ \isaconst{zf{\isacharunderscore}{\kern0pt}syntax{\isachardot}{\kern0pt}zz{\isacharunderscore}{\kern0pt}zwf{\isacharunderscore}{\kern0pt}prf}\ {\isasymlbrace}\isaconst{roNot}{\isasymrbrace}\ {\isasymlbrace}\isaconst{roOr}{\isasymrbrace}\ {\isasymlbrace}\isaconst{roEq}{\isasymrbrace}\ {\isadigit{1}}{\isadigit{0}}\ {\isadigit{1}}{\isadigit{1}}\ \isavar{P}{\isacharsemicolon}{\kern0pt}\ \isavar{P}\ {\isasymC}{\isasymlbrakk}\isavar{{\isasymGamma}}\ {\isasymturnstile}\ \isavar{c}{\isasymrbrakk}{\isasymrbrakk}\ {\isasymLongrightarrow}\ \isaconst{gsetW{\isachardot}{\kern0pt}gz{\isacharunderscore}{\kern0pt}J}\ \isaconst{trmNat}\ {\isacharparenleft}{\kern0pt}\isactrlbold {\isacharequal}{\kern0pt}{\isacharparenright}{\kern0pt}\ \isaconst{rga{\isachardot}{\kern0pt}hfMem}\ {\isacharparenleft}{\kern0pt}{\isacharparenleft}{\kern0pt}\isactrlbold {\isasymcdot}{\isacharparenright}{\kern0pt}\ \isactrlbold A{\isacharparenright}{\kern0pt}\ \isavar{ent}\ \isavar{{\isasymGamma}}\ \isavar{c}}%
}%
\SNIP{Hybrids-Paper-Statements:thm:ir-allTI+3-0}{%
\isakeywordONE{thm}\isamarkupfalse%
\ ir{\isacharunderscore}{\kern0pt}allTI%
\isanewline%
}%
\SNIP{Hybrids-Paper-Statements:thm:ir-allTI+3-1}{%
\isa{{\isasymlbrakk}\isaconst{gcalc{\isacharunderscore}{\kern0pt}ati}\ \isavar{ent}{\isacharsemicolon}{\kern0pt}\ \isavar{ent}\ \isavar{{\isasymGamma}}\ {\isacharparenleft}{\kern0pt}\isactrlbold A\ \isactrlbold {\isasymcdot}\ {\isacharparenleft}{\kern0pt}\isactrlbold {\isasymlambda}{\isacharparenleft}{\kern0pt}{\isacharparenleft}{\kern0pt}{\isasymupharpoonleft}\isavar{u}{\isacharparenright}{\kern0pt}\ \isactrlbold {\isasymcdot}\ \isactrlbold v\isactrlsub {\isadigit{0}}\ \isactrlbold B{\isacharparenright}{\kern0pt}{\isacharparenright}{\kern0pt}{\isacharparenright}{\kern0pt}{\isasymrbrakk}\ {\isasymLongrightarrow}\ \isavar{ent}\ \isavar{{\isasymGamma}}\ {\isacharparenleft}{\kern0pt}\isactrlbold A\ \isactrlbold {\isasymcdot}\ \isavar{u}\ \isactrlbold B{\isacharparenright}{\kern0pt}}%
}%
\SNIP{Hybrids-Paper-Statements:thm:ir-allTI-open+2-0}{%
\isakeywordONE{thm}\isamarkupfalse%
\ ir{\isacharunderscore}{\kern0pt}allTI{\isacharunderscore}{\kern0pt}open%
\isanewline%
}%
\SNIP{Hybrids-Paper-Statements:thm:ir-allTI-open+2-1}{%
\isa{{\isasymlbrakk}\isaconst{gcalc{\isacharunderscore}{\kern0pt}ati}\ \isavar{ent}{\isacharsemicolon}{\kern0pt}\ \isavar{ent}\ {\isacharparenleft}{\kern0pt}\isactrlbold v\isactrlsub {\isadigit{0}}\ \isactrlbold N\ {\isasymtriangleright}\ {\isasymupharpoonleft}\isavar{{\isasymGamma}}{\isacharparenright}{\kern0pt}\ {\isacharparenleft}{\kern0pt}\isavar{c}\ \isactrlbold B{\isacharparenright}{\kern0pt}{\isasymrbrakk}\ {\isasymLongrightarrow}\ \isavar{ent}\ \isavar{{\isasymGamma}}\ {\isacharparenleft}{\kern0pt}\isactrlbold A\ \isactrlbold {\isasymcdot}\ {\isacharparenleft}{\kern0pt}\isactrlbold {\isasymlambda}\isavar{c}{\isacharparenright}{\kern0pt}\ \isactrlbold B{\isacharparenright}{\kern0pt}}%
}%
\SNIP{Hybrids-Paper-Statements:context:rga+17-0}{%
\isakeywordONE{context}\isamarkupfalse%
\ rga%
}%
\SNIP{Hybrids-Paper-Statements:thm:cert-sem-gap+1-0}{%
\isakeywordONE{thm}\isamarkupfalse%
\ cert{\isacharunderscore}{\kern0pt}sem{\isacharunderscore}{\kern0pt}gap%
\isanewline%
}%
\SNIP{Hybrids-Paper-Statements:thm:cert-sem-gap+1-1}{%
\isa{{\isasymlbrakk}{\isasymAnd}\isabound{w}{\isachardot}{\kern0pt}\ \isavar{Tr}\ {\isacharparenleft}{\kern0pt}\isactrlbold A\ \isactrlbold {\isasymcdot}\ \isabound{w}{\isacharparenright}{\kern0pt}\ {\isasymLongrightarrow}\ \isavar{Cert}\ \isabound{w}{\isacharsemicolon}{\kern0pt}\ {\isasymAnd}\isabound{w}{\isachardot}{\kern0pt}\ \isavar{Fa}\ {\isacharparenleft}{\kern0pt}\isactrlbold A\ \isactrlbold {\isasymcdot}\ \isabound{w}{\isacharparenright}{\kern0pt}\ {\isasymLongrightarrow}\ {\isasymexists}\isabound{n}{\isachardot}{\kern0pt}\ \isavar{Fa}\ {\isacharparenleft}{\kern0pt}\isabound{w}\ \isactrlbold {\isasymcdot}\ {\isacharparenleft}{\kern0pt}\isactrlbold n\isabound{n}{\isacharparenright}{\kern0pt}{\isacharparenright}{\kern0pt}{\isacharsemicolon}{\kern0pt}\ {\isasymAnd}\isabound{x}\ \isabound{n}{\isachardot}{\kern0pt}\ \isavar{Fa}\ {\isacharparenleft}{\kern0pt}\isavar{u}\ \isabound{x}\ \isactrlbold {\isasymcdot}\ {\isacharparenleft}{\kern0pt}\isactrlbold n\isabound{n}{\isacharparenright}{\kern0pt}{\isacharparenright}{\kern0pt}\ {\isasymLongrightarrow}\ \isabound{x}\ {\isasymnotin}\ \isavar{NH}{\isacharsemicolon}{\kern0pt}\ {\isasymAnd}\isabound{x}{\isachardot}{\kern0pt}\ \isavar{Cert}\ {\isacharparenleft}{\kern0pt}\isavar{u}\ \isabound{x}{\isacharparenright}{\kern0pt}\ {\isasymLongrightarrow}\ \isavar{D}\ \isabound{x}{\isacharsemicolon}{\kern0pt}\ {\isasymAnd}\isabound{x}{\isachardot}{\kern0pt}\ \isavar{D}\ \isabound{x}\ {\isasymLongrightarrow}\ \isabound{x}\ {\isasymin}\ \isavar{NH}{\isacharsemicolon}{\kern0pt}\ \isaconst{renp}\ \isavar{D}{\isacharsemicolon}{\kern0pt}\ {\isasymnot}\ \isaconst{rens}\ \isavar{NH}{\isasymrbrakk}\ {\isasymLongrightarrow}\ {\isasymexists}\isabound{x}{\isachardot}{\kern0pt}\ \isabound{x}\ {\isasymin}\ \isavar{NH}\ {\isasymand}\ {\isasymnot}\ \isavar{Tr}\ {\isacharparenleft}{\kern0pt}\isactrlbold A\ \isactrlbold {\isasymcdot}\ \isavar{u}\ \isabound{x}{\isacharparenright}{\kern0pt}\ {\isasymand}\ {\isasymnot}\ \isavar{Fa}\ {\isacharparenleft}{\kern0pt}\isactrlbold A\ \isactrlbold {\isasymcdot}\ \isavar{u}\ \isabound{x}{\isacharparenright}{\kern0pt}}%
}%
\SNIP{Hybrids-Paper-Statements:thm:hat-cert-gen+1-0}{%
\isakeywordONE{thm}\isamarkupfalse%
\ hat{\isacharunderscore}{\kern0pt}cert{\isacharunderscore}{\kern0pt}gen%
\isanewline%
}%
\SNIP{Hybrids-Paper-Statements:thm:hat-cert-gen+1-1}{%
\isa{{\isasymlbrakk}\isaconst{renp}\ {\isacharparenleft}{\kern0pt}{\isasymlambda}\isabound{x}{\isachardot}{\kern0pt}\ \isavar{ent}\ {\isasymemptyset}\ {\isacharparenleft}{\kern0pt}\isaconst{ouniv}\ \isabound{x}{\isacharparenright}{\kern0pt}{\isacharparenright}{\kern0pt}{\isacharsemicolon}{\kern0pt}\ {\isasymAnd}\isabound{c}{\isachardot}{\kern0pt}\ {\isasymemptyset}\ {\isasymturnstile}\ \isabound{c}\ {\isasymLongrightarrow}\ \isavar{ent}\ {\isasymemptyset}\ \isabound{c}{\isacharsemicolon}{\kern0pt}\ {\isasymAnd}\isabound{x}{\isachardot}{\kern0pt}\ \isavar{ent}\ {\isacharbraceleft}{\kern0pt}{\isacharbar}{\kern0pt}\isactrlbold v\isactrlsub {\isadigit{0}}\ \isactrlbold N{\isacharbar}{\kern0pt}{\isacharbraceright}{\kern0pt}\ {\isacharparenleft}{\kern0pt}{\isacharparenleft}{\kern0pt}{\isasymupharpoonleft}\isaconst{ofam}\ \isabound{x}{\isacharparenright}{\kern0pt}\ \isactrlbold {\isasymcdot}\ \isactrlbold v\isactrlsub {\isadigit{0}}{\isacharparenright}{\kern0pt}\ {\isasymLongrightarrow}\ \isavar{ent}\ {\isasymemptyset}\ {\isacharparenleft}{\kern0pt}\isactrlbold A\ \isactrlbold {\isasymcdot}\ \isaconst{ofam}\ \isabound{x}{\isacharparenright}{\kern0pt}{\isacharsemicolon}{\kern0pt}\ {\isasymAnd}\isabound{x}{\isachardot}{\kern0pt}\ \isavar{ent}\ {\isasymemptyset}\ {\isacharparenleft}{\kern0pt}\isactrlbold A\ \isactrlbold {\isasymcdot}\ \isaconst{ofam}\ \isabound{x}\ \isactrlbold B{\isacharparenright}{\kern0pt}{\isacharsemicolon}{\kern0pt}\ {\isasymAnd}\isabound{w}{\isachardot}{\kern0pt}\ \isavar{Tr}\ {\isacharparenleft}{\kern0pt}\isactrlbold A\ \isactrlbold {\isasymcdot}\ \isabound{w}{\isacharparenright}{\kern0pt}\ {\isasymLongrightarrow}\ \isavar{ent}\ {\isacharbraceleft}{\kern0pt}{\isacharbar}{\kern0pt}\isactrlbold v\isactrlsub {\isadigit{0}}\ \isactrlbold N{\isacharbar}{\kern0pt}{\isacharbraceright}{\kern0pt}\ {\isacharparenleft}{\kern0pt}{\isacharparenleft}{\kern0pt}{\isasymupharpoonleft}\isabound{w}{\isacharparenright}{\kern0pt}\ \isactrlbold {\isasymcdot}\ \isactrlbold v\isactrlsub {\isadigit{0}}{\isacharparenright}{\kern0pt}{\isacharsemicolon}{\kern0pt}\ {\isasymAnd}\isabound{w}{\isachardot}{\kern0pt}\ \isavar{Fa}\ {\isacharparenleft}{\kern0pt}\isactrlbold A\ \isactrlbold {\isasymcdot}\ \isabound{w}{\isacharparenright}{\kern0pt}\ {\isasymLongrightarrow}\ {\isasymexists}\isabound{n}{\isachardot}{\kern0pt}\ \isavar{Fa}\ {\isacharparenleft}{\kern0pt}\isabound{w}\ \isactrlbold {\isasymcdot}\ {\isacharparenleft}{\kern0pt}\isactrlbold n\isabound{n}{\isacharparenright}{\kern0pt}{\isacharparenright}{\kern0pt}{\isacharsemicolon}{\kern0pt}\ {\isasymAnd}\isabound{a}\ \isabound{b}{\isachardot}{\kern0pt}\ \isavar{Tr}\ {\isacharparenleft}{\kern0pt}\isabound{a}\ \isactrlbold {\isasymor}\ \isabound{b}{\isacharparenright}{\kern0pt}\ {\isasymLongrightarrow}\ \isavar{Tr}\ \isabound{a}\ {\isasymor}\ \isavar{Tr}\ \isabound{b}{\isacharsemicolon}{\kern0pt}\ {\isasymAnd}\isabound{a}{\isachardot}{\kern0pt}\ \isavar{Tr}\ {\isacharparenleft}{\kern0pt}\isactrlbold {\isasymnot}\isabound{a}{\isacharparenright}{\kern0pt}\ {\isasymLongrightarrow}\ \isavar{Fa}\ \isabound{a}{\isacharsemicolon}{\kern0pt}\ {\isasymAnd}\isabound{t}{\isachardot}{\kern0pt}\ \isavar{Fa}\ \isabound{t}\ {\isasymLongrightarrow}\ {\isasymnot}\ \isavar{Tr}\ \isabound{t}{\isacharsemicolon}{\kern0pt}\ {\isasymAnd}\isabound{c}{\isachardot}{\kern0pt}\ {\isasymemptyset}\ {\isasymturnstile}\ \isabound{c}\ {\isasymLongrightarrow}\ \isavar{Tr}\ \isabound{c}{\isasymrbrakk}\ {\isasymLongrightarrow}\ {\isasymexists}\isabound{c}{\isachardot}{\kern0pt}\ \isaconst{wft}\ \isabound{c}\ {\isasymand}\ \isaconst{Syntax{\isacharunderscore}{\kern0pt}Term{\isachardot}{\kern0pt}closed}\ \isabound{c}\ {\isasymand}\ \isavar{ent}\ {\isasymemptyset}\ \isabound{c}\ {\isasymand}\ {\isasymnot}\ \isavar{Tr}\ \isabound{c}}%
}%
\SNIP{Hybrids-Paper-Statements:thm:hat-cert-gen-witness+1-0}{%
\isakeywordONE{thm}\isamarkupfalse%
\ hat{\isacharunderscore}{\kern0pt}cert{\isacharunderscore}{\kern0pt}gen{\isacharunderscore}{\kern0pt}witness%
\isanewline%
}%
\SNIP{Hybrids-Paper-Statements:thm:hat-cert-gen-witness+1-1}{%
\isa{{\isasymlbrakk}\isaconst{renp}\ {\isacharparenleft}{\kern0pt}{\isasymlambda}\isabound{x}{\isachardot}{\kern0pt}\ \isavar{ent}\ {\isasymemptyset}\ {\isacharparenleft}{\kern0pt}\isaconst{ouniv}\ \isabound{x}{\isacharparenright}{\kern0pt}{\isacharparenright}{\kern0pt}{\isacharsemicolon}{\kern0pt}\ {\isasymAnd}\isabound{c}{\isachardot}{\kern0pt}\ {\isasymemptyset}\ {\isasymturnstile}\ \isabound{c}\ {\isasymLongrightarrow}\ \isavar{ent}\ {\isasymemptyset}\ \isabound{c}{\isacharsemicolon}{\kern0pt}\ {\isasymAnd}\isabound{x}{\isachardot}{\kern0pt}\ \isavar{ent}\ {\isacharbraceleft}{\kern0pt}{\isacharbar}{\kern0pt}\isactrlbold v\isactrlsub {\isadigit{0}}\ \isactrlbold N{\isacharbar}{\kern0pt}{\isacharbraceright}{\kern0pt}\ {\isacharparenleft}{\kern0pt}{\isacharparenleft}{\kern0pt}{\isasymupharpoonleft}\isaconst{ofam}\ \isabound{x}{\isacharparenright}{\kern0pt}\ \isactrlbold {\isasymcdot}\ \isactrlbold v\isactrlsub {\isadigit{0}}{\isacharparenright}{\kern0pt}\ {\isasymLongrightarrow}\ \isavar{ent}\ {\isasymemptyset}\ {\isacharparenleft}{\kern0pt}\isactrlbold A\ \isactrlbold {\isasymcdot}\ \isaconst{ofam}\ \isabound{x}{\isacharparenright}{\kern0pt}{\isacharsemicolon}{\kern0pt}\ {\isasymAnd}\isabound{x}{\isachardot}{\kern0pt}\ \isavar{ent}\ {\isasymemptyset}\ {\isacharparenleft}{\kern0pt}\isactrlbold A\ \isactrlbold {\isasymcdot}\ \isaconst{ofam}\ \isabound{x}\ \isactrlbold B{\isacharparenright}{\kern0pt}{\isacharsemicolon}{\kern0pt}\ {\isasymAnd}\isabound{w}{\isachardot}{\kern0pt}\ \isavar{Tr}\ {\isacharparenleft}{\kern0pt}\isactrlbold A\ \isactrlbold {\isasymcdot}\ \isabound{w}{\isacharparenright}{\kern0pt}\ {\isasymLongrightarrow}\ \isavar{ent}\ {\isacharbraceleft}{\kern0pt}{\isacharbar}{\kern0pt}\isactrlbold v\isactrlsub {\isadigit{0}}\ \isactrlbold N{\isacharbar}{\kern0pt}{\isacharbraceright}{\kern0pt}\ {\isacharparenleft}{\kern0pt}{\isacharparenleft}{\kern0pt}{\isasymupharpoonleft}\isabound{w}{\isacharparenright}{\kern0pt}\ \isactrlbold {\isasymcdot}\ \isactrlbold v\isactrlsub {\isadigit{0}}{\isacharparenright}{\kern0pt}{\isacharsemicolon}{\kern0pt}\ {\isasymAnd}\isabound{w}{\isachardot}{\kern0pt}\ \isavar{Fa}\ {\isacharparenleft}{\kern0pt}\isactrlbold A\ \isactrlbold {\isasymcdot}\ \isabound{w}{\isacharparenright}{\kern0pt}\ {\isasymLongrightarrow}\ {\isasymexists}\isabound{n}{\isachardot}{\kern0pt}\ \isavar{Fa}\ {\isacharparenleft}{\kern0pt}\isabound{w}\ \isactrlbold {\isasymcdot}\ {\isacharparenleft}{\kern0pt}\isactrlbold n\isabound{n}{\isacharparenright}{\kern0pt}{\isacharparenright}{\kern0pt}{\isacharsemicolon}{\kern0pt}\ {\isasymAnd}\isabound{a}\ \isabound{b}{\isachardot}{\kern0pt}\ \isavar{Tr}\ {\isacharparenleft}{\kern0pt}\isabound{a}\ \isactrlbold {\isasymor}\ \isabound{b}{\isacharparenright}{\kern0pt}\ {\isasymLongrightarrow}\ \isavar{Tr}\ \isabound{a}\ {\isasymor}\ \isavar{Tr}\ \isabound{b}{\isacharsemicolon}{\kern0pt}\ {\isasymAnd}\isabound{a}{\isachardot}{\kern0pt}\ \isavar{Tr}\ {\isacharparenleft}{\kern0pt}\isactrlbold {\isasymnot}\isabound{a}{\isacharparenright}{\kern0pt}\ {\isasymLongrightarrow}\ \isavar{Fa}\ \isabound{a}{\isacharsemicolon}{\kern0pt}\ {\isasymAnd}\isabound{t}{\isachardot}{\kern0pt}\ \isavar{Fa}\ \isabound{t}\ {\isasymLongrightarrow}\ {\isasymnot}\ \isavar{Tr}\ \isabound{t}{\isacharsemicolon}{\kern0pt}\ {\isasymAnd}\isabound{c}{\isachardot}{\kern0pt}\ {\isasymemptyset}\ {\isasymturnstile}\ \isabound{c}\ {\isasymLongrightarrow}\ \isavar{Tr}\ \isabound{c}{\isasymrbrakk}\ {\isasymLongrightarrow}\ {\isasymexists}\isabound{x}{\isachardot}{\kern0pt}\ \isabound{x}\ {\isasymin}\ {\isacharminus}{\kern0pt}\ \isaconst{diagK}\ {\isasymand}\ \isavar{ent}\ {\isasymemptyset}\ {\isacharparenleft}{\kern0pt}\isactrlbold A\ \isactrlbold {\isasymcdot}\ \isaconst{ofam}\ \isabound{x}\ \isactrlbold B{\isacharparenright}{\kern0pt}\ {\isasymand}\ {\isasymnot}\ \isavar{Tr}\ {\isacharparenleft}{\kern0pt}\isactrlbold A\ \isactrlbold {\isasymcdot}\ \isaconst{ofam}\ \isabound{x}\ \isactrlbold B{\isacharparenright}{\kern0pt}\ {\isasymor}\ \isabound{x}\ {\isasymnotin}\ {\isacharminus}{\kern0pt}\ \isaconst{diagK}\ {\isasymand}\ \isavar{ent}\ {\isasymemptyset}\ {\isacharparenleft}{\kern0pt}\isaconst{ouniv}\ \isabound{x}{\isacharparenright}{\kern0pt}\ {\isasymand}\ {\isasymnot}\ \isavar{Tr}\ {\isacharparenleft}{\kern0pt}\isaconst{ouniv}\ \isabound{x}{\isacharparenright}{\kern0pt}}%
}%
\SNIP{Hybrids-Paper-Statements:thm:hat-not-cert-sound-gen+1-0}{%
\isakeywordONE{thm}\isamarkupfalse%
\ hat{\isacharunderscore}{\kern0pt}not{\isacharunderscore}{\kern0pt}cert{\isacharunderscore}{\kern0pt}sound{\isacharunderscore}{\kern0pt}gen%
\isanewline%
}%
\SNIP{Hybrids-Paper-Statements:thm:hat-not-cert-sound-gen+1-1}{%
\isa{{\isasymlbrakk}\isaconst{renp}\ {\isacharparenleft}{\kern0pt}{\isasymlambda}\isabound{x}{\isachardot}{\kern0pt}\ \isavar{ent}\ {\isasymemptyset}\ {\isacharparenleft}{\kern0pt}\isaconst{ouniv}\ \isabound{x}{\isacharparenright}{\kern0pt}{\isacharparenright}{\kern0pt}{\isacharsemicolon}{\kern0pt}\ {\isasymAnd}\isabound{c}{\isachardot}{\kern0pt}\ {\isasymemptyset}\ {\isasymturnstile}\ \isabound{c}\ {\isasymLongrightarrow}\ \isavar{ent}\ {\isasymemptyset}\ \isabound{c}{\isacharsemicolon}{\kern0pt}\ {\isasymAnd}\isabound{x}{\isachardot}{\kern0pt}\ \isavar{ent}\ {\isacharbraceleft}{\kern0pt}{\isacharbar}{\kern0pt}\isactrlbold v\isactrlsub {\isadigit{0}}\ \isactrlbold N{\isacharbar}{\kern0pt}{\isacharbraceright}{\kern0pt}\ {\isacharparenleft}{\kern0pt}{\isacharparenleft}{\kern0pt}{\isasymupharpoonleft}\isaconst{ofam}\ \isabound{x}{\isacharparenright}{\kern0pt}\ \isactrlbold {\isasymcdot}\ \isactrlbold v\isactrlsub {\isadigit{0}}{\isacharparenright}{\kern0pt}\ {\isasymLongrightarrow}\ \isavar{ent}\ {\isasymemptyset}\ {\isacharparenleft}{\kern0pt}\isactrlbold A\ \isactrlbold {\isasymcdot}\ \isaconst{ofam}\ \isabound{x}{\isacharparenright}{\kern0pt}{\isacharsemicolon}{\kern0pt}\ {\isasymAnd}\isabound{x}{\isachardot}{\kern0pt}\ \isavar{ent}\ {\isasymemptyset}\ {\isacharparenleft}{\kern0pt}\isactrlbold A\ \isactrlbold {\isasymcdot}\ \isaconst{ofam}\ \isabound{x}\ \isactrlbold B{\isacharparenright}{\kern0pt}{\isacharsemicolon}{\kern0pt}\ {\isasymAnd}\isabound{w}{\isachardot}{\kern0pt}\ \isavar{Tr}\ {\isacharparenleft}{\kern0pt}\isactrlbold A\ \isactrlbold {\isasymcdot}\ \isabound{w}{\isacharparenright}{\kern0pt}\ {\isasymLongrightarrow}\ \isavar{ent}\ {\isacharbraceleft}{\kern0pt}{\isacharbar}{\kern0pt}\isactrlbold v\isactrlsub {\isadigit{0}}\ \isactrlbold N{\isacharbar}{\kern0pt}{\isacharbraceright}{\kern0pt}\ {\isacharparenleft}{\kern0pt}{\isacharparenleft}{\kern0pt}{\isasymupharpoonleft}\isabound{w}{\isacharparenright}{\kern0pt}\ \isactrlbold {\isasymcdot}\ \isactrlbold v\isactrlsub {\isadigit{0}}{\isacharparenright}{\kern0pt}{\isacharsemicolon}{\kern0pt}\ {\isasymAnd}\isabound{w}{\isachardot}{\kern0pt}\ \isavar{Fa}\ {\isacharparenleft}{\kern0pt}\isactrlbold A\ \isactrlbold {\isasymcdot}\ \isabound{w}{\isacharparenright}{\kern0pt}\ {\isasymLongrightarrow}\ {\isasymexists}\isabound{n}{\isachardot}{\kern0pt}\ \isavar{Fa}\ {\isacharparenleft}{\kern0pt}\isabound{w}\ \isactrlbold {\isasymcdot}\ {\isacharparenleft}{\kern0pt}\isactrlbold n\isabound{n}{\isacharparenright}{\kern0pt}{\isacharparenright}{\kern0pt}{\isacharsemicolon}{\kern0pt}\ {\isasymAnd}\isabound{a}\ \isabound{b}{\isachardot}{\kern0pt}\ \isavar{Tr}\ {\isacharparenleft}{\kern0pt}\isabound{a}\ \isactrlbold {\isasymor}\ \isabound{b}{\isacharparenright}{\kern0pt}\ {\isasymLongrightarrow}\ \isavar{Tr}\ \isabound{a}\ {\isasymor}\ \isavar{Tr}\ \isabound{b}{\isacharsemicolon}{\kern0pt}\ {\isasymAnd}\isabound{a}{\isachardot}{\kern0pt}\ \isavar{Tr}\ {\isacharparenleft}{\kern0pt}\isactrlbold {\isasymnot}\isabound{a}{\isacharparenright}{\kern0pt}\ {\isasymLongrightarrow}\ \isavar{Fa}\ \isabound{a}{\isacharsemicolon}{\kern0pt}\ {\isasymAnd}\isabound{t}{\isachardot}{\kern0pt}\ \isavar{Fa}\ \isabound{t}\ {\isasymLongrightarrow}\ {\isasymnot}\ \isavar{Tr}\ \isabound{t}{\isasymrbrakk}\ {\isasymLongrightarrow}\ {\isasymnot}\ {\isacharparenleft}{\kern0pt}{\isasymforall}\isabound{c}{\isachardot}{\kern0pt}\ \isavar{ent}\ {\isasymemptyset}\ \isabound{c}\ {\isasymlongrightarrow}\ \isavar{Tr}\ \isabound{c}{\isacharparenright}{\kern0pt}}%
}%
\SNIP{Hybrids-Paper-Statements:thm:omv-liar-unvalued+1-0}{%
\isakeywordONE{thm}\isamarkupfalse%
\ omv{\isacharunderscore}{\kern0pt}liar{\isacharunderscore}{\kern0pt}unvalued%
\isanewline%
}%
\SNIP{Hybrids-Paper-Statements:thm:omv-liar-unvalued+1-1}{%
\isa{{\isasymnot}\ \isaconst{omv}\ \isaconst{trmLiar}\ \isavar{r}}%
}%
\SNIP{Hybrids-Paper-Statements:thm:rga-liar-lem-explosive+1-0}{%
\isakeywordONE{thm}\isamarkupfalse%
\ rga{\isacharunderscore}{\kern0pt}liar{\isacharunderscore}{\kern0pt}lem{\isacharunderscore}{\kern0pt}explosive%
\isanewline%
}%
\SNIP{Hybrids-Paper-Statements:thm:rga-liar-lem-explosive+1-1}{%
\isa{\isaconst{wft}\ \isavar{c}\ {\isasymLongrightarrow}\ \isaconst{trmLiar}\ \isactrlbold {\isasymor}\ \isactrlbold {\isasymnot}\isaconst{trmLiar}\ {\isasymtriangleright}\ \isavar{{\isasymGamma}}\ {\isasymturnstile}\ \isavar{c}}%
}%
\SNIP{Hybrids-Paper-Statements:thm:adr-adopt+1-0}{%
\isakeywordONE{thm}\isamarkupfalse%
\ adr{\isacharunderscore}{\kern0pt}adopt%
\isanewline%
}%
\SNIP{Hybrids-Paper-Statements:thm:adr-adopt+1-1}{%
\isa{{\isasymlbrakk}\isaconst{prf{\isacharunderscore}{\kern0pt}derives{\isachardot}{\kern0pt}entails}\ \isaconst{adr{\isacharunderscore}{\kern0pt}derives}\ \isavar{{\isasymGamma}}\ {\isacharparenleft}{\kern0pt}\isaconst{adrW}\ \isavar{F}\ \isavar{u}{\isacharparenright}{\kern0pt}{\isacharsemicolon}{\kern0pt}\ \isaconst{wft}\ \isavar{u}{\isacharsemicolon}{\kern0pt}\ \isaconst{Syntax{\isacharunderscore}{\kern0pt}Term{\isachardot}{\kern0pt}closed}\ \isavar{u}{\isasymrbrakk}\ {\isasymLongrightarrow}\ \isaconst{prf{\isacharunderscore}{\kern0pt}derives{\isachardot}{\kern0pt}entails}\ \isaconst{adr{\isacharunderscore}{\kern0pt}derives}\ \isavar{{\isasymGamma}}\ {\isacharparenleft}{\kern0pt}\isactrlbold A\ \isactrlbold {\isasymcdot}\ \isavar{u}{\isacharparenright}{\kern0pt}}%
}%
\SNIP{Hybrids-Paper-Statements:thm:adr-adopt-omv+1-0}{%
\isakeywordONE{thm}\isamarkupfalse%
\ adr{\isacharunderscore}{\kern0pt}adopt{\isacharunderscore}{\kern0pt}omv%
\isanewline%
}%
\SNIP{Hybrids-Paper-Statements:thm:adr-adopt-omv+1-1}{%
\isa{{\isasymlbrakk}\isaconst{wft}\ \isavar{u}{\isacharsemicolon}{\kern0pt}\ \isaconst{Syntax{\isacharunderscore}{\kern0pt}Term{\isachardot}{\kern0pt}closed}\ \isavar{u}{\isacharsemicolon}{\kern0pt}\ \isaconst{omv}\ {\isacharparenleft}{\kern0pt}\isaconst{adrW}\ \isavar{F}\ \isavar{u}{\isacharparenright}{\kern0pt}\ {\isasymlbrace}\isaconst{True}{\isasymrbrace}{\isasymrbrakk}\ {\isasymLongrightarrow}\ \isaconst{omv}\ {\isacharparenleft}{\kern0pt}\isactrlbold A\ \isactrlbold {\isasymcdot}\ \isavar{u}{\isacharparenright}{\kern0pt}\ {\isasymlbrace}\isaconst{True}{\isasymrbrace}}%
}%
\SNIP{Hybrids-Paper-Statements:thm:adr-afree-matrix+1-0}{%
\isakeywordONE{thm}\isamarkupfalse%
\ adr{\isacharunderscore}{\kern0pt}afree{\isacharunderscore}{\kern0pt}matrix%
\isanewline%
}%
\SNIP{Hybrids-Paper-Statements:thm:adr-afree-matrix+1-1}{%
\isa{\isaconst{afree}\ {\isacharparenleft}{\kern0pt}\isaconst{iChk}\ {\isacharparenleft}{\kern0pt}\isaconst{cmp}\ \isavar{F}\ \isactrlbold {\isasymcdot}\ {\isacharparenleft}{\kern0pt}\isactrlbold n\isavar{n}{\isacharparenright}{\kern0pt}\ \isactrlbold {\isasymcdot}\ {\isacharparenleft}{\kern0pt}\isactrlbold n\isavar{n}{\isacharparenright}{\kern0pt}{\isacharparenright}{\kern0pt}\ {\isacharparenleft}{\kern0pt}\isaconst{adrInst}\ \isavar{u}\ {\isacharparenleft}{\kern0pt}\isactrlbold n\isavar{n}{\isacharparenright}{\kern0pt}{\isacharparenright}{\kern0pt}{\isacharparenright}{\kern0pt}}%
}%
\SNIP{Hybrids-Paper-Statements:thm:chkG-iChkD-accept-of-parts+1-0}{%
\isakeywordONE{thm}\isamarkupfalse%
\ chkG{\isacharunderscore}{\kern0pt}iChkD{\isacharunderscore}{\kern0pt}accept{\isacharunderscore}{\kern0pt}of{\isacharunderscore}{\kern0pt}parts%
\isanewline%
}%
\SNIP{Hybrids-Paper-Statements:thm:chkG-iChkD-accept-of-parts+1-1}{%
\isa{{\isasymlbrakk}{\isasymAnd}\isabound{P}\ \isabound{{\isasymGamma}}\ \isabound{c}{\isachardot}{\kern0pt}\ {\isacharparenleft}{\kern0pt}\isaconst{pr{\isadigit{2}}fi}\ \isavar{Dt}\ {\isasymlangle}{\isasymlbrace}\isabound{P}{\isasymrbrace}{\isacharcomma}{\kern0pt}{\isasymlbrace}\isabound{{\isasymGamma}}{\isasymrbrace}{\isasymrangle}\ {\isasymlbrace}\isabound{c}{\isasymrbrace}\ {\isasymnoteq}\ {\isadigit{0}}{\isacharparenright}{\kern0pt}\ {\isacharequal}{\kern0pt}\ \isavar{D}\ \isabound{P}\ \isabound{{\isasymGamma}}\ \isabound{c}{\isacharsemicolon}{\kern0pt}\ \isaconst{prf{\isacharunderscore}{\kern0pt}derives{\isachardot}{\kern0pt}valid}\ \isavar{D}\ {\isacharparenleft}{\kern0pt}{\isacharparenleft}{\kern0pt}{\isasymemptyset}{\isacharcomma}{\kern0pt}\ \isavar{c}{\isacharparenright}{\kern0pt}\ {\isacharhash}{\kern0pt}\ \isavar{Q}{\isacharparenright}{\kern0pt}{\isasymrbrakk}\ {\isasymLongrightarrow}\ {\isasymemptyset}\ {\isasymturnstile}\ \isaconst{iChkD}\ \isavar{Dt}\ {\isacharparenleft}{\kern0pt}\isactrlbold n{\isasymlbrace}{\isacharparenleft}{\kern0pt}{\isasymemptyset}{\isacharcomma}{\kern0pt}\ \isavar{c}{\isacharparenright}{\kern0pt}\ {\isacharhash}{\kern0pt}\ \isavar{Q}{\isasymrbrace}{\isacharparenright}{\kern0pt}\ {\isacharparenleft}{\kern0pt}\isactrlbold n{\isasymlbrace}\isavar{c}{\isasymrbrace}{\isacharparenright}{\kern0pt}}%
}%
\SNIP{Hybrids-Paper-Statements:thm:chkG-iChkD-genuine-proves+1-0}{%
\isakeywordONE{thm}\isamarkupfalse%
\ chkG{\isacharunderscore}{\kern0pt}iChkD{\isacharunderscore}{\kern0pt}genuine{\isacharunderscore}{\kern0pt}proves%
\isanewline%
}%
\SNIP{Hybrids-Paper-Statements:thm:chkG-iChkD-genuine-proves+1-1}{%
\isa{{\isasymlbrakk}{\isasymAnd}\isabound{P}\ \isabound{{\isasymGamma}}\ \isabound{c}{\isachardot}{\kern0pt}\ {\isacharparenleft}{\kern0pt}\isaconst{pr{\isadigit{2}}fi}\ \isavar{Dt}\ {\isasymlangle}{\isasymlbrace}\isabound{P}{\isasymrbrace}{\isacharcomma}{\kern0pt}{\isasymlbrace}\isabound{{\isasymGamma}}{\isasymrbrace}{\isasymrangle}\ {\isasymlbrace}\isabound{c}{\isasymrbrace}\ {\isasymnoteq}\ {\isadigit{0}}{\isacharparenright}{\kern0pt}\ {\isacharequal}{\kern0pt}\ \isavar{D}\ \isabound{P}\ \isabound{{\isasymGamma}}\ \isabound{c}{\isacharsemicolon}{\kern0pt}\ {\isasymemptyset}\ {\isasymturnstile}\ \isaconst{iChkD}\ \isavar{Dt}\ {\isacharparenleft}{\kern0pt}\isactrlbold n\isavar{p}{\isacharparenright}{\kern0pt}\ {\isacharparenleft}{\kern0pt}\isactrlbold n{\isasymlbrace}\isavar{c}{\isasymrbrace}{\isacharparenright}{\kern0pt}{\isasymrbrakk}\ {\isasymLongrightarrow}\ {\isasymexists}\isabound{P}{\isachardot}{\kern0pt}\ \isavar{p}\ {\isacharequal}{\kern0pt}\ {\isasymlbrace}\isabound{P}{\isasymrbrace}\ {\isasymand}\ \isaconst{prf{\isacharunderscore}{\kern0pt}derives{\isachardot}{\kern0pt}proves}\ \isavar{D}\ \isabound{P}\ {\isasymemptyset}\ \isavar{c}}%
}%
\SNIP{Hybrids-Paper-Statements:thm:closed-val+1-0}{%
\isakeywordONE{thm}\isamarkupfalse%
\ closed{\isacharunderscore}{\kern0pt}val%
\isanewline%
}%
\SNIP{Hybrids-Paper-Statements:thm:closed-val+1-1}{%
\isa{{\isasymemptyset}\ {\isasymturnstile}\ \isavar{C}\ \isactrlbold N\ {\isasymLongrightarrow}\ {\isasymexists}\isabound{v}{\isachardot}{\kern0pt}\ {\isasymemptyset}\ {\isasymturnstile}\ \isavar{C}\ \isactrlbold {\isacharequal}{\kern0pt}\ \isactrlbold n\isabound{v}}%
}%
\SNIP{Hybrids-Paper-Statements:thm:cm-codes-N+1-0}{%
\isakeywordONE{thm}\isamarkupfalse%
\ cm{\isacharunderscore}{\kern0pt}codes{\isacharunderscore}{\kern0pt}N%
\isanewline%
}%
\SNIP{Hybrids-Paper-Statements:thm:cm-codes-N+1-1}{%
\isa{\isavar{{\isasymGamma}}\ {\isasymturnstile}\ \isaconst{cmSuc}\ \isactrlbold N\isasep\isanewline%
}%
\SNIP{Hybrids-Paper-Statements:thm:cm-codes-N+1-2}{%
\isavar{{\isasymGamma}}\ {\isasymturnstile}\ \isaconst{cmFSuc}\ \isactrlbold N\isasep\isanewline%
}%
\SNIP{Hybrids-Paper-Statements:thm:cm-codes-N+1-3}{%
\isavar{{\isasymGamma}}\ {\isasymturnstile}\ \isavar{n}\ \isactrlbold N\ {\isasymLongrightarrow}\ \isavar{{\isasymGamma}}\ {\isasymturnstile}\ \isaconst{cmNum}\ \isavar{n}\ \isactrlbold N\isasep\isanewline%
}%
\SNIP{Hybrids-Paper-Statements:thm:cm-codes-N+1-4}{%
\isavar{{\isasymGamma}}\ {\isasymturnstile}\ \isavar{a}\ \isactrlbold N\ {\isasymLongrightarrow}\ \isavar{{\isasymGamma}}\ {\isasymturnstile}\ \isaconst{cmFArg}\ \isavar{a}\ \isactrlbold N\isasep\isanewline%
}%
\SNIP{Hybrids-Paper-Statements:thm:cm-codes-N+1-5}{%
{\isasymlbrakk}\isavar{{\isasymGamma}}\ {\isasymturnstile}\ \isavar{a}\ \isactrlbold N{\isacharsemicolon}{\kern0pt}\ \isavar{{\isasymGamma}}\ {\isasymturnstile}\ \isavar{b}\ \isactrlbold N{\isasymrbrakk}\ {\isasymLongrightarrow}\ \isavar{{\isasymGamma}}\ {\isasymturnstile}\ \isaconst{cmApp}\ \isavar{a}\ \isavar{b}\ \isactrlbold N}%
}%
\SNIP{Hybrids-Paper-Statements:thm:cm-val-fun+1-0}{%
\isakeywordONE{thm}\isamarkupfalse%
\ cm{\isacharunderscore}{\kern0pt}val{\isacharunderscore}{\kern0pt}fun%
\isanewline%
}%
\SNIP{Hybrids-Paper-Statements:thm:cm-val-fun+1-1}{%
\isa{{\isasymlbrakk}\isavar{{\isasymGamma}}\ {\isasymturnstile}\ \isavar{c}\ \isactrlbold N{\isacharsemicolon}{\kern0pt}\ \isavar{{\isasymGamma}}\ {\isasymturnstile}\ \isavar{v}\ \isactrlbold N{\isacharsemicolon}{\kern0pt}\ \isavar{{\isasymGamma}}\ {\isasymturnstile}\ \isavar{w}\ \isactrlbold N{\isacharsemicolon}{\kern0pt}\ \isavar{{\isasymGamma}}\ {\isasymturnstile}\ \isaconst{cmVal}\ \isavar{c}\ \isavar{v}{\isacharsemicolon}{\kern0pt}\ \isavar{{\isasymGamma}}\ {\isasymturnstile}\ \isaconst{cmVal}\ \isavar{c}\ \isavar{w}{\isasymrbrakk}\ {\isasymLongrightarrow}\ \isavar{{\isasymGamma}}\ {\isasymturnstile}\ \isavar{v}\ \isactrlbold {\isacharequal}{\kern0pt}\ \isavar{w}}%
}%
\SNIP{Hybrids-Paper-Statements:thm:cz-DR-grd-valid+1-0}{%
\isakeywordONE{thm}\isamarkupfalse%
\ cz{\isacharunderscore}{\kern0pt}DR{\isacharunderscore}{\kern0pt}grd{\isacharunderscore}{\kern0pt}valid%
\isanewline%
}%
\SNIP{Hybrids-Paper-Statements:thm:cz-DR-grd-valid+1-1}{%
\isa{{\isasymlbrakk}\isaconst{prf{\isacharunderscore}{\kern0pt}derives{\isachardot}{\kern0pt}valid}\ {\isacharparenleft}{\kern0pt}\isaconst{cz{\isacharunderscore}{\kern0pt}DR}\ \isavar{Rs}{\isacharparenright}{\kern0pt}\ \isavar{Q}{\isacharsemicolon}{\kern0pt}\ \isaconst{cz{\isacharunderscore}{\kern0pt}gprf}\ \isavar{Q}{\isasymrbrakk}\ {\isasymLongrightarrow}\ \isaconst{prf{\isacharunderscore}{\kern0pt}derives{\isachardot}{\kern0pt}valid}\ {\isacharparenleft}{\kern0pt}\isaconst{cz{\isacharunderscore}{\kern0pt}DR}\ {\isacharparenleft}{\kern0pt}\isaconst{map}\ \isaconst{cz{\isacharunderscore}{\kern0pt}grd}\ \isavar{Rs}{\isacharparenright}{\kern0pt}{\isacharparenright}{\kern0pt}\ \isavar{Q}}%
}%
\SNIP{Hybrids-Paper-Statements:thm:cz-acceptS-of-mem+1-0}{%
\isakeywordONE{thm}\isamarkupfalse%
\ cz{\isacharunderscore}{\kern0pt}acceptS{\isacharunderscore}{\kern0pt}of{\isacharunderscore}{\kern0pt}mem%
\isanewline%
}%
\SNIP{Hybrids-Paper-Statements:thm:cz-acceptS-of-mem+1-1}{%
\isa{{\isasymlbrakk}\isaconst{crows}\ \isavar{Rd}\ {\isacharparenleft}{\kern0pt}\isaconst{map}\ \isaconst{cz{\isacharunderscore}{\kern0pt}grd}\ \isavar{Rr}{\isacharparenright}{\kern0pt}{\isacharsemicolon}{\kern0pt}\ \isaconst{set}\ \isaconst{cz{\isacharunderscore}{\kern0pt}relFin}\ {\isasymsubseteq}\ \isaconst{set}\ \isavar{Rr}{\isacharsemicolon}{\kern0pt}\ \isaconst{prf{\isacharunderscore}{\kern0pt}derives{\isachardot}{\kern0pt}valid}\ {\isacharparenleft}{\kern0pt}\isaconst{cz{\isacharunderscore}{\kern0pt}DR}\ {\isacharparenleft}{\kern0pt}\isaconst{map}\ \isaconst{cz{\isacharunderscore}{\kern0pt}grd}\ \isavar{Rr}{\isacharparenright}{\kern0pt}{\isacharparenright}{\kern0pt}\ \isavar{Q}{\isacharsemicolon}{\kern0pt}\ \isavar{Q}\ {\isasymC}{\isasymlbrakk}{\isacharbraceleft}{\kern0pt}{\isacharbar}{\kern0pt}{\isacharbar}{\kern0pt}{\isacharbraceright}{\kern0pt}\ {\isasymturnstile}\ \isavar{c}{\isasymrbrakk}{\isacharsemicolon}{\kern0pt}\ \isaconst{cz{\isacharunderscore}{\kern0pt}ngd}\ {\isacharbraceleft}{\kern0pt}{\isacharbar}{\kern0pt}{\isacharbar}{\kern0pt}{\isacharbraceright}{\kern0pt}\ \isavar{c}{\isasymrbrakk}\ {\isasymLongrightarrow}\ {\isasymexists}\isabound{L}{\isachardot}{\kern0pt}\ {\isasymemptyset}\ {\isasymturnstile}\ \isaconst{iChkD}\ {\isacharparenleft}{\kern0pt}\isaconst{drvChkIdxG}\ \isavar{Rd}{\isacharparenright}{\kern0pt}\ {\isacharparenleft}{\kern0pt}\isactrlbold n\isabound{L}{\isacharparenright}{\kern0pt}\ {\isacharparenleft}{\kern0pt}\isactrlbold n{\isasymlbrace}\isavar{c}{\isasymrbrace}{\isacharparenright}{\kern0pt}}%
}%
\SNIP{Hybrids-Paper-Statements:thm:cz-adm-gen+1-0}{%
\isakeywordONE{thm}\isamarkupfalse%
\ cz{\isacharunderscore}{\kern0pt}adm{\isacharunderscore}{\kern0pt}gen%
\isanewline%
}%
\SNIP{Hybrids-Paper-Statements:thm:cz-adm-gen+1-1}{%
\isa{{\isasymlbrakk}{\isasymAnd}\isabound{R}\ \isabound{P}\ \isabound{{\isasymGamma}}\ \isabound{c}{\isachardot}{\kern0pt}\ {\isasymlbrakk}\isabound{R}\ {\isasymin}\ \isaconst{set}\ \isavar{Rs}{\isacharsemicolon}{\kern0pt}\ \isabound{R}\ \isabound{P}\ \isabound{{\isasymGamma}}\ \isabound{c}{\isacharsemicolon}{\kern0pt}\ \isavar{Inv}\ \isabound{{\isasymGamma}}\ \isabound{c}{\isacharsemicolon}{\kern0pt}\ \isavar{Fm}\ \isabound{c}{\isacharsemicolon}{\kern0pt}\ {\isasymforall}\isabound{{\isasymDelta}}\ \isabound{d}{\isachardot}{\kern0pt}\ \isabound{P}\ {\isasymC}{\isasymlbrakk}\isabound{{\isasymDelta}}\ {\isasymturnstile}\ \isabound{d}{\isasymrbrakk}\ {\isasymlongrightarrow}\ \isavar{Inv}\ \isabound{{\isasymDelta}}\ \isabound{d}{\isacharsemicolon}{\kern0pt}\ {\isasymforall}\isabound{{\isasymDelta}}\ \isabound{d}{\isachardot}{\kern0pt}\ \isabound{P}\ {\isasymC}{\isasymlbrakk}\isabound{{\isasymDelta}}\ {\isasymturnstile}\ \isabound{d}{\isasymrbrakk}\ {\isasymlongrightarrow}\ \isavar{Fm}\ \isabound{d}\ {\isasymlongrightarrow}\ \isavar{Thm}\ \isabound{{\isasymDelta}}\ \isabound{d}{\isasymrbrakk}\ {\isasymLongrightarrow}\ \isavar{Thm}\ \isabound{{\isasymGamma}}\ \isabound{c}{\isacharsemicolon}{\kern0pt}\ \isaconst{prf{\isacharunderscore}{\kern0pt}derives{\isachardot}{\kern0pt}valid}\ {\isacharparenleft}{\kern0pt}\isaconst{cz{\isacharunderscore}{\kern0pt}DR}\ {\isacharparenleft}{\kern0pt}\isaconst{map}\ {\isacharparenleft}{\kern0pt}{\isasymlambda}\isabound{R}\ \isabound{P}\ \isabound{{\isasymGamma}}\ \isabound{c}{\isachardot}{\kern0pt}\ \isabound{R}\ \isabound{P}\ \isabound{{\isasymGamma}}\ \isabound{c}\ {\isasymand}\ \isavar{Inv}\ \isabound{{\isasymGamma}}\ \isabound{c}{\isacharparenright}{\kern0pt}\ \isavar{Rs}{\isacharparenright}{\kern0pt}{\isacharparenright}{\kern0pt}\ \isavar{P}{\isasymrbrakk}\ {\isasymLongrightarrow}\ {\isacharparenleft}{\kern0pt}{\isasymforall}\isabound{{\isasymDelta}}\ \isabound{d}{\isachardot}{\kern0pt}\ \isavar{P}\ {\isasymC}{\isasymlbrakk}\isabound{{\isasymDelta}}\ {\isasymturnstile}\ \isabound{d}{\isasymrbrakk}\ {\isasymlongrightarrow}\ \isavar{Inv}\ \isabound{{\isasymDelta}}\ \isabound{d}{\isacharparenright}{\kern0pt}\ {\isasymand}\ {\isacharparenleft}{\kern0pt}{\isasymforall}\isabound{{\isasymDelta}}\ \isabound{d}{\isachardot}{\kern0pt}\ \isavar{P}\ {\isasymC}{\isasymlbrakk}\isabound{{\isasymDelta}}\ {\isasymturnstile}\ \isabound{d}{\isasymrbrakk}\ {\isasymlongrightarrow}\ \isavar{Fm}\ \isabound{d}\ {\isasymlongrightarrow}\ \isavar{Thm}\ \isabound{{\isasymDelta}}\ \isabound{d}{\isacharparenright}{\kern0pt}}%
}%
\SNIP{Hybrids-Paper-Statements:thm:cz-adm-rlxW+1-0}{%
\isakeywordONE{thm}\isamarkupfalse%
\ cz{\isacharunderscore}{\kern0pt}adm{\isacharunderscore}{\kern0pt}rlxW%
\isanewline%
}%
\SNIP{Hybrids-Paper-Statements:thm:cz-adm-rlxW+1-1}{%
\isa{{\isasymforall}\isabound{R}{\isasymin}\isaconst{set}\ {\isacharparenleft}{\kern0pt}\isaconst{cz{\isacharunderscore}{\kern0pt}rlxW}\ \isavar{wac}{\isacharparenright}{\kern0pt}{\isachardot}{\kern0pt}\ \isaconst{cz{\isacharunderscore}{\kern0pt}admR}\ {\isacharparenleft}{\kern0pt}{\isasymlambda}{\isacharunderscore}{\kern0pt}{\isachardot}{\kern0pt}\ \isaconst{True}{\isacharparenright}{\kern0pt}\ \isavar{wac}\ \isabound{R}}%
}%
\SNIP{Hybrids-Paper-Statements:thm:cz-allE-reads-idx+1-0}{%
\isakeywordONE{thm}\isamarkupfalse%
\ cz{\isacharunderscore}{\kern0pt}allE{\isacharunderscore}{\kern0pt}reads{\isacharunderscore}{\kern0pt}idx%
\isanewline%
}%
\SNIP{Hybrids-Paper-Statements:thm:cz-allE-reads-idx+1-1}{%
\isa{\isaconst{cz{\isacharunderscore}{\kern0pt}allE{\isacharunderscore}{\kern0pt}reads}\ \isaconst{cz{\isacharunderscore}{\kern0pt}allEIdx}}%
}%
\SNIP{Hybrids-Paper-Statements:thm:cz-allI-reads-idx+1-0}{%
\isakeywordONE{thm}\isamarkupfalse%
\ cz{\isacharunderscore}{\kern0pt}allI{\isacharunderscore}{\kern0pt}reads{\isacharunderscore}{\kern0pt}idx%
\isanewline%
}%
\SNIP{Hybrids-Paper-Statements:thm:cz-allI-reads-idx+1-1}{%
\isa{\isaconst{cz{\isacharunderscore}{\kern0pt}allI{\isacharunderscore}{\kern0pt}reads}\ \isaconst{cz{\isacharunderscore}{\kern0pt}allIIdx}}%
}%
\SNIP{Hybrids-Paper-Statements:thm:cz-axC-fires+1-0}{%
\isakeywordONE{thm}\isamarkupfalse%
\ cz{\isacharunderscore}{\kern0pt}axC{\isacharunderscore}{\kern0pt}fires%
\isanewline%
}%
\SNIP{Hybrids-Paper-Statements:thm:cz-axC-fires+1-1}{%
\isa{\isaconst{cz{\isacharunderscore}{\kern0pt}rel{\isacharunderscore}{\kern0pt}axC}\ \isavar{{\isasymphi}}\ \isavar{P}\ \isavar{{\isasymGamma}}\ \isavar{c}\ {\isasymLongrightarrow}\ \isaconst{pr{\isadigit{2}}fi}\ {\isacharparenleft}{\kern0pt}\isaconst{cz{\isacharunderscore}{\kern0pt}axIdx}\ \isavar{{\isasymphi}}{\isacharparenright}{\kern0pt}\ {\isasymlangle}{\isasymlbrace}\isavar{P}{\isasymrbrace}{\isacharcomma}{\kern0pt}{\isasymlbrace}\isavar{{\isasymGamma}}{\isasymrbrace}{\isasymrangle}\ {\isasymlbrace}\isavar{c}{\isasymrbrace}\ {\isasymnoteq}\ {\isadigit{0}}}%
}%
\SNIP{Hybrids-Paper-Statements:thm:cz-ax-read+1-0}{%
\isakeywordONE{thm}\isamarkupfalse%
\ cz{\isacharunderscore}{\kern0pt}ax{\isacharunderscore}{\kern0pt}read%
\isanewline%
}%
\SNIP{Hybrids-Paper-Statements:thm:cz-ax-read+1-1}{%
\isa{{\isasymlbrakk}\isavar{{\isasymGamma}}\ {\isasymturnstile}\ \isavar{k}\ \isactrlbold N{\isacharsemicolon}{\kern0pt}\ \isavar{{\isasymGamma}}\ {\isasymturnstile}\ \isaconst{cmp}\ {\isacharparenleft}{\kern0pt}\isaconst{cz{\isacharunderscore}{\kern0pt}axIdx}\ \isavar{{\isasymphi}}{\isacharparenright}{\kern0pt}\ \isactrlbold {\isasymcdot}\ \isaconst{cpPair}\ {\isacharparenleft}{\kern0pt}\isaconst{cpSnd}\ \isavar{k}{\isacharparenright}{\kern0pt}\ {\isacharparenleft}{\kern0pt}\isaconst{cpFst}\ {\isacharparenleft}{\kern0pt}\isaconst{cpFst}\ \isavar{k}{\isacharparenright}{\kern0pt}{\isacharparenright}{\kern0pt}\ \isactrlbold {\isasymcdot}\ \isaconst{cpSnd}\ {\isacharparenleft}{\kern0pt}\isaconst{cpFst}\ \isavar{k}{\isacharparenright}{\kern0pt}\ \isactrlbold {\isasymnoteq}\ \isactrlbold {\isadigit{0}}{\isasymrbrakk}\ {\isasymLongrightarrow}\ \isavar{{\isasymGamma}}\ {\isasymturnstile}\ \isaconst{cpSnd}\ {\isacharparenleft}{\kern0pt}\isaconst{cpFst}\ \isavar{k}{\isacharparenright}{\kern0pt}\ \isactrlbold {\isacharequal}{\kern0pt}\ \isactrlbold n{\isasymlbrace}\isavar{{\isasymphi}}{\isasymrbrace}}%
}%
\SNIP{Hybrids-Paper-Statements:thm:cz-badE-num+1-0}{%
\isakeywordONE{thm}\isamarkupfalse%
\ cz{\isacharunderscore}{\kern0pt}badE{\isacharunderscore}{\kern0pt}num%
\isanewline%
}%
\SNIP{Hybrids-Paper-Statements:thm:cz-badE-num+1-1}{%
\isa{{\isasymemptyset}\ {\isasymturnstile}\ \isaconst{cz{\isacharunderscore}{\kern0pt}badE}\ \isactrlbold {\isacharequal}{\kern0pt}\ \isactrlbold n{\isasymlbrace}\isactrlbold {\isasymnot}\isactrlbold v\isactrlsub {\isadigit{0}}\ \isactrlbold {\isacharequal}{\kern0pt}\ \isactrlbold v\isactrlsub {\isadigit{0}}{\isasymrbrace}}%
}%
\SNIP{Hybrids-Paper-Statements:thm:cz-compl-genG+1-0}{%
\isakeywordONE{thm}\isamarkupfalse%
\ cz{\isacharunderscore}{\kern0pt}compl{\isacharunderscore}{\kern0pt}genG%
\isanewline%
}%
\SNIP{Hybrids-Paper-Statements:thm:cz-compl-genG+1-1}{%
\isa{{\isasymlbrakk}\isaconst{set}\ \isaconst{cz{\isacharunderscore}{\kern0pt}relFin}\ {\isasymsubseteq}\ \isaconst{set}\ \isavar{Rs}{\isacharsemicolon}{\kern0pt}\ \isavar{Ax}\ {\isacharparenleft}{\kern0pt}\isaconst{zf{\isacharunderscore}{\kern0pt}syntax{\isachardot}{\kern0pt}zf{\isacharunderscore}{\kern0pt}inf}\ {\isasymlbrace}\isaconst{roNot}{\isasymrbrace}\ {\isasymlbrace}\isaconst{roOr}{\isasymrbrace}\ {\isasymlbrace}\isaconst{roEq}{\isasymrbrace}\ {\isadigit{1}}{\isadigit{0}}\ {\isadigit{1}}{\isadigit{1}}{\isacharparenright}{\kern0pt}\ {\isasymLongrightarrow}\ \isaconst{cz{\isacharunderscore}{\kern0pt}rel{\isacharunderscore}{\kern0pt}axC}\ {\isacharparenleft}{\kern0pt}\isaconst{zf{\isacharunderscore}{\kern0pt}syntax{\isachardot}{\kern0pt}zf{\isacharunderscore}{\kern0pt}inf}\ {\isasymlbrace}\isaconst{roNot}{\isasymrbrace}\ {\isasymlbrace}\isaconst{roOr}{\isasymrbrace}\ {\isasymlbrace}\isaconst{roEq}{\isasymrbrace}\ {\isadigit{1}}{\isadigit{0}}\ {\isadigit{1}}{\isadigit{1}}{\isacharparenright}{\kern0pt}\ {\isasymin}\ \isaconst{set}\ \isavar{Rs}{\isacharsemicolon}{\kern0pt}\ \isavar{wac}\ {\isasymLongrightarrow}\ \isaconst{cz{\isacharunderscore}{\kern0pt}rel{\isacharunderscore}{\kern0pt}axC}\ {\isacharparenleft}{\kern0pt}\isaconst{zf{\isacharunderscore}{\kern0pt}syntax{\isachardot}{\kern0pt}zf{\isacharunderscore}{\kern0pt}ac}\ {\isasymlbrace}\isaconst{roNot}{\isasymrbrace}\ {\isasymlbrace}\isaconst{roOr}{\isasymrbrace}\ {\isasymlbrace}\isaconst{roEq}{\isasymrbrace}\ {\isadigit{1}}{\isadigit{0}}\ {\isadigit{1}}{\isadigit{1}}{\isacharparenright}{\kern0pt}\ {\isasymin}\ \isaconst{set}\ \isavar{Rs}{\isacharsemicolon}{\kern0pt}\ \isaconst{prf{\isacharunderscore}{\kern0pt}derives{\isachardot}{\kern0pt}valid}\ {\isacharparenleft}{\kern0pt}\isaconst{gz{\isacharunderscore}{\kern0pt}zder}\ \isavar{Dn}\ \isavar{Ax}\ \isavar{wac}{\isacharparenright}{\kern0pt}\ \isavar{P}{\isacharsemicolon}{\kern0pt}\ \isaconst{zf{\isacharunderscore}{\kern0pt}syntax{\isachardot}{\kern0pt}zz{\isacharunderscore}{\kern0pt}zwf{\isacharunderscore}{\kern0pt}prf}\ {\isasymlbrace}\isaconst{roNot}{\isasymrbrace}\ {\isasymlbrace}\isaconst{roOr}{\isasymrbrace}\ {\isasymlbrace}\isaconst{roEq}{\isasymrbrace}\ {\isadigit{1}}{\isadigit{0}}\ {\isadigit{1}}{\isadigit{1}}\ \isavar{P}{\isasymrbrakk}\ {\isasymLongrightarrow}\ {\isasymexists}\isabound{Q}{\isachardot}{\kern0pt}\ \isaconst{prf{\isacharunderscore}{\kern0pt}derives{\isachardot}{\kern0pt}valid}\ {\isacharparenleft}{\kern0pt}\isaconst{cz{\isacharunderscore}{\kern0pt}DR}\ \isavar{Rs}{\isacharparenright}{\kern0pt}\ \isabound{Q}\ {\isasymand}\ \isaconst{cz{\isacharunderscore}{\kern0pt}gprf}\ \isabound{Q}\ {\isasymand}\ \isaconst{set}\ \isavar{P}\ {\isasymsubseteq}\ \isaconst{set}\ \isabound{Q}}%
}%
\SNIP{Hybrids-Paper-Statements:thm:cz-compl-relS+1-0}{%
\isakeywordONE{thm}\isamarkupfalse%
\ cz{\isacharunderscore}{\kern0pt}compl{\isacharunderscore}{\kern0pt}relS%
\isanewline%
}%
\SNIP{Hybrids-Paper-Statements:thm:cz-compl-relS+1-1}{%
\isa{{\isasymlbrakk}\isaconst{prf{\isacharunderscore}{\kern0pt}derives{\isachardot}{\kern0pt}valid}\ {\isacharparenleft}{\kern0pt}\isaconst{zf{\isacharunderscore}{\kern0pt}syntax{\isachardot}{\kern0pt}derives}\ {\isasymlbrace}\isaconst{roNot}{\isasymrbrace}\ {\isasymlbrace}\isaconst{roOr}{\isasymrbrace}\ {\isasymlbrace}\isaconst{roEq}{\isasymrbrace}\ {\isadigit{1}}{\isadigit{0}}\ {\isadigit{1}}{\isadigit{1}}\ \isavar{wac}{\isacharparenright}{\kern0pt}\ \isavar{P}{\isacharsemicolon}{\kern0pt}\ \isaconst{zf{\isacharunderscore}{\kern0pt}syntax{\isachardot}{\kern0pt}zz{\isacharunderscore}{\kern0pt}zwf{\isacharunderscore}{\kern0pt}prf}\ {\isasymlbrace}\isaconst{roNot}{\isasymrbrace}\ {\isasymlbrace}\isaconst{roOr}{\isasymrbrace}\ {\isasymlbrace}\isaconst{roEq}{\isasymrbrace}\ {\isadigit{1}}{\isadigit{0}}\ {\isadigit{1}}{\isadigit{1}}\ \isavar{P}{\isacharsemicolon}{\kern0pt}\ \isavar{P}\ {\isasymC}{\isasymlbrakk}\isavar{{\isasymGamma}}\ {\isasymturnstile}\ \isavar{c}{\isasymrbrakk}{\isasymrbrakk}\ {\isasymLongrightarrow}\ {\isasymexists}\isabound{Q}{\isachardot}{\kern0pt}\ \isaconst{prf{\isacharunderscore}{\kern0pt}derives{\isachardot}{\kern0pt}valid}\ {\isacharparenleft}{\kern0pt}\isaconst{cz{\isacharunderscore}{\kern0pt}DR}\ {\isacharparenleft}{\kern0pt}\isaconst{cz{\isacharunderscore}{\kern0pt}relS}\ \isavar{wac}{\isacharparenright}{\kern0pt}{\isacharparenright}{\kern0pt}\ \isabound{Q}\ {\isasymand}\ \isabound{Q}\ {\isasymC}{\isasymlbrakk}\isavar{{\isasymGamma}}\ {\isasymturnstile}\ \isavar{c}{\isasymrbrakk}}%
}%
\SNIP{Hybrids-Paper-Statements:thm:cz-compl-stepG+1-0}{%
\isakeywordONE{thm}\isamarkupfalse%
\ cz{\isacharunderscore}{\kern0pt}compl{\isacharunderscore}{\kern0pt}stepG%
\isanewline%
}%
\SNIP{Hybrids-Paper-Statements:thm:cz-compl-stepG+1-1}{%
\isa{{\isasymlbrakk}\isaconst{set}\ \isaconst{cz{\isacharunderscore}{\kern0pt}relFin}\ {\isasymsubseteq}\ \isaconst{set}\ \isavar{Rs}{\isacharsemicolon}{\kern0pt}\ \isavar{Ax}\ {\isacharparenleft}{\kern0pt}\isaconst{zf{\isacharunderscore}{\kern0pt}syntax{\isachardot}{\kern0pt}zf{\isacharunderscore}{\kern0pt}inf}\ {\isasymlbrace}\isaconst{roNot}{\isasymrbrace}\ {\isasymlbrace}\isaconst{roOr}{\isasymrbrace}\ {\isasymlbrace}\isaconst{roEq}{\isasymrbrace}\ {\isadigit{1}}{\isadigit{0}}\ {\isadigit{1}}{\isadigit{1}}{\isacharparenright}{\kern0pt}\ {\isasymLongrightarrow}\ \isaconst{cz{\isacharunderscore}{\kern0pt}rel{\isacharunderscore}{\kern0pt}axC}\ {\isacharparenleft}{\kern0pt}\isaconst{zf{\isacharunderscore}{\kern0pt}syntax{\isachardot}{\kern0pt}zf{\isacharunderscore}{\kern0pt}inf}\ {\isasymlbrace}\isaconst{roNot}{\isasymrbrace}\ {\isasymlbrace}\isaconst{roOr}{\isasymrbrace}\ {\isasymlbrace}\isaconst{roEq}{\isasymrbrace}\ {\isadigit{1}}{\isadigit{0}}\ {\isadigit{1}}{\isadigit{1}}{\isacharparenright}{\kern0pt}\ {\isasymin}\ \isaconst{set}\ \isavar{Rs}{\isacharsemicolon}{\kern0pt}\ \isavar{wac}\ {\isasymLongrightarrow}\ \isaconst{cz{\isacharunderscore}{\kern0pt}rel{\isacharunderscore}{\kern0pt}axC}\ {\isacharparenleft}{\kern0pt}\isaconst{zf{\isacharunderscore}{\kern0pt}syntax{\isachardot}{\kern0pt}zf{\isacharunderscore}{\kern0pt}ac}\ {\isasymlbrace}\isaconst{roNot}{\isasymrbrace}\ {\isasymlbrace}\isaconst{roOr}{\isasymrbrace}\ {\isasymlbrace}\isaconst{roEq}{\isasymrbrace}\ {\isadigit{1}}{\isadigit{0}}\ {\isadigit{1}}{\isadigit{1}}{\isacharparenright}{\kern0pt}\ {\isasymin}\ \isaconst{set}\ \isavar{Rs}{\isacharsemicolon}{\kern0pt}\ \isaconst{gz{\isacharunderscore}{\kern0pt}zder}\ \isavar{Dn}\ \isavar{Ax}\ \isavar{wac}\ \isavar{P}\ \isavar{{\isasymGamma}}\ \isavar{c}{\isacharsemicolon}{\kern0pt}\ \isaconst{zf{\isacharunderscore}{\kern0pt}syntax{\isachardot}{\kern0pt}zz{\isacharunderscore}{\kern0pt}zwf{\isacharunderscore}{\kern0pt}prf}\ {\isasymlbrace}\isaconst{roNot}{\isasymrbrace}\ {\isasymlbrace}\isaconst{roOr}{\isasymrbrace}\ {\isasymlbrace}\isaconst{roEq}{\isasymrbrace}\ {\isadigit{1}}{\isadigit{0}}\ {\isadigit{1}}{\isadigit{1}}\ {\isacharparenleft}{\kern0pt}{\isacharparenleft}{\kern0pt}\isavar{{\isasymGamma}}{\isacharcomma}{\kern0pt}\ \isavar{c}{\isacharparenright}{\kern0pt}\ {\isacharhash}{\kern0pt}\ \isavar{P}{\isacharparenright}{\kern0pt}{\isacharsemicolon}{\kern0pt}\ \isaconst{prf{\isacharunderscore}{\kern0pt}derives{\isachardot}{\kern0pt}valid}\ {\isacharparenleft}{\kern0pt}\isaconst{cz{\isacharunderscore}{\kern0pt}DR}\ \isavar{Rs}{\isacharparenright}{\kern0pt}\ \isavar{Q}{\isacharsemicolon}{\kern0pt}\ \isaconst{cz{\isacharunderscore}{\kern0pt}gprf}\ \isavar{Q}{\isacharsemicolon}{\kern0pt}\ \isaconst{set}\ \isavar{P}\ {\isasymsubseteq}\ \isaconst{set}\ \isavar{Q}{\isasymrbrakk}\ {\isasymLongrightarrow}\ {\isasymexists}\isabound{Q{\isacharprime}{\kern0pt}}{\isachardot}{\kern0pt}\ \isaconst{prf{\isacharunderscore}{\kern0pt}derives{\isachardot}{\kern0pt}valid}\ {\isacharparenleft}{\kern0pt}\isaconst{cz{\isacharunderscore}{\kern0pt}DR}\ \isavar{Rs}{\isacharparenright}{\kern0pt}\ \isabound{Q{\isacharprime}{\kern0pt}}\ {\isasymand}\ \isaconst{cz{\isacharunderscore}{\kern0pt}gprf}\ \isabound{Q{\isacharprime}{\kern0pt}}\ {\isasymand}\ \isaconst{set}\ \isavar{Q}\ {\isasymsubseteq}\ \isaconst{set}\ \isabound{Q{\isacharprime}{\kern0pt}}\ {\isasymand}\ \isabound{Q{\isacharprime}{\kern0pt}}\ {\isasymC}{\isasymlbrakk}\isavar{{\isasymGamma}}\ {\isasymturnstile}\ \isavar{c}{\isasymrbrakk}}%
}%
\SNIP{Hybrids-Paper-Statements:thm:cz-hyp-read+1-0}{%
\isakeywordONE{thm}\isamarkupfalse%
\ cz{\isacharunderscore}{\kern0pt}hyp{\isacharunderscore}{\kern0pt}read%
\isanewline%
}%
\SNIP{Hybrids-Paper-Statements:thm:cz-hyp-read+1-1}{%
\isa{{\isasymlbrakk}\isavar{{\isasymGamma}}\ {\isasymturnstile}\ \isavar{k}\ \isactrlbold N{\isacharsemicolon}{\kern0pt}\ \isavar{{\isasymGamma}}\ {\isasymturnstile}\ \isaconst{cmp}\ \isaconst{cz{\isacharunderscore}{\kern0pt}hypIdx}\ \isactrlbold {\isasymcdot}\ \isaconst{cpPair}\ {\isacharparenleft}{\kern0pt}\isaconst{cpSnd}\ \isavar{k}{\isacharparenright}{\kern0pt}\ {\isacharparenleft}{\kern0pt}\isaconst{cpFst}\ {\isacharparenleft}{\kern0pt}\isaconst{cpFst}\ \isavar{k}{\isacharparenright}{\kern0pt}{\isacharparenright}{\kern0pt}\ \isactrlbold {\isasymcdot}\ \isaconst{cpSnd}\ {\isacharparenleft}{\kern0pt}\isaconst{cpFst}\ \isavar{k}{\isacharparenright}{\kern0pt}\ \isactrlbold {\isasymnoteq}\ \isactrlbold {\isadigit{0}}{\isasymrbrakk}\ {\isasymLongrightarrow}\ \isavar{{\isasymGamma}}\ {\isasymturnstile}\ \isaconst{cmp}\ \isaconst{insetHdIdx}\ \isactrlbold {\isasymcdot}\ \isaconst{cpPair}\ {\isacharparenleft}{\kern0pt}\isactrlbold S\ \isaconst{cpSnd}\ {\isacharparenleft}{\kern0pt}\isaconst{cpFst}\ \isavar{k}{\isacharparenright}{\kern0pt}{\isacharparenright}{\kern0pt}\ {\isacharparenleft}{\kern0pt}\isaconst{cpFst}\ {\isacharparenleft}{\kern0pt}\isaconst{cpFst}\ \isavar{k}{\isacharparenright}{\kern0pt}{\isacharparenright}{\kern0pt}\ \isactrlbold {\isasymcdot}\ {\isacharparenleft}{\kern0pt}\isaconst{cmp}\ \isaconst{length{\isacharunderscore}{\kern0pt}encIdx}\ \isactrlbold {\isasymcdot}\ \isaconst{cpFst}\ {\isacharparenleft}{\kern0pt}\isaconst{cpFst}\ \isavar{k}{\isacharparenright}{\kern0pt}\ \isactrlbold {\isasymcdot}\ \isaconst{cpFst}\ {\isacharparenleft}{\kern0pt}\isaconst{cpFst}\ \isavar{k}{\isacharparenright}{\kern0pt}{\isacharparenright}{\kern0pt}\ \isactrlbold {\isasymnoteq}\ \isactrlbold {\isadigit{0}}}%
}%
\SNIP{Hybrids-Paper-Statements:thm:cz-mem-pos+1-0}{%
\isakeywordONE{thm}\isamarkupfalse%
\ cz{\isacharunderscore}{\kern0pt}mem{\isacharunderscore}{\kern0pt}pos%
\isanewline%
}%
\SNIP{Hybrids-Paper-Statements:thm:cz-mem-pos+1-1}{%
\isa{{\isasymlbrakk}\isavar{{\isasymGamma}}\ {\isasymturnstile}\ \isavar{H}\ \isactrlbold N{\isacharsemicolon}{\kern0pt}\ \isavar{{\isasymGamma}}\ {\isasymturnstile}\ \isavar{y}\ \isactrlbold N{\isacharsemicolon}{\kern0pt}\ \isavar{{\isasymGamma}}\ {\isasymturnstile}\ \isaconst{cmp}\ \isaconst{insetHdIdx}\ \isactrlbold {\isasymcdot}\ \isaconst{cpPair}\ {\isacharparenleft}{\kern0pt}\isactrlbold S\ \isavar{y}{\isacharparenright}{\kern0pt}\ \isavar{H}\ \isactrlbold {\isasymcdot}\ {\isacharparenleft}{\kern0pt}\isaconst{cmp}\ \isaconst{length{\isacharunderscore}{\kern0pt}encIdx}\ \isactrlbold {\isasymcdot}\ \isavar{H}\ \isactrlbold {\isasymcdot}\ \isavar{H}{\isacharparenright}{\kern0pt}\ \isactrlbold {\isasymnoteq}\ \isactrlbold {\isadigit{0}}{\isasymrbrakk}\ {\isasymLongrightarrow}\ \isavar{{\isasymGamma}}\ {\isasymturnstile}\ \isactrlbold {\isasymnot}\isaconst{gfold{\isacharunderscore}{\kern0pt}ball}\ {\isacharparenleft}{\kern0pt}\isaconst{cmp}\ \isaconst{length{\isacharunderscore}{\kern0pt}encIdx}\ \isactrlbold {\isasymcdot}\ \isavar{H}\ \isactrlbold {\isasymcdot}\ \isavar{H}{\isacharparenright}{\kern0pt}\ {\isacharparenleft}{\kern0pt}\isactrlbold {\isasymnot}\isaconst{lstIdx}\ {\isacharparenleft}{\kern0pt}{\isasymupharpoonleft}\isavar{H}{\isacharparenright}{\kern0pt}\ \isactrlbold v\isactrlsub {\isadigit{0}}\ \isactrlbold {\isacharequal}{\kern0pt}\ {\isasymupharpoonleft}\isavar{y}{\isacharparenright}{\kern0pt}}%
}%
\SNIP{Hybrids-Paper-Statements:thm:cz-ngIdx-iff+1-0}{%
\isakeywordONE{thm}\isamarkupfalse%
\ cz{\isacharunderscore}{\kern0pt}ngIdx{\isacharunderscore}{\kern0pt}iff%
\isanewline%
}%
\SNIP{Hybrids-Paper-Statements:thm:cz-ngIdx-iff+1-1}{%
\isa{{\isacharparenleft}{\kern0pt}\isaconst{pr{\isadigit{2}}fi}\ \isaconst{cz{\isacharunderscore}{\kern0pt}ngIdx}\ {\isasymlangle}{\isasymlbrace}\isavar{P}{\isasymrbrace}{\isacharcomma}{\kern0pt}{\isasymlbrace}\isavar{{\isasymGamma}}{\isasymrbrace}{\isasymrangle}\ {\isasymlbrace}\isavar{c}{\isasymrbrace}\ {\isasymnoteq}\ {\isadigit{0}}{\isacharparenright}{\kern0pt}\ {\isacharequal}{\kern0pt}\ \isaconst{cz{\isacharunderscore}{\kern0pt}ngd}\ \isavar{{\isasymGamma}}\ \isavar{c}}%
}%
\SNIP{Hybrids-Paper-Statements:thm:cz-payload-inert+1-0}{%
\isakeywordONE{thm}\isamarkupfalse%
\ cz{\isacharunderscore}{\kern0pt}payload{\isacharunderscore}{\kern0pt}inert%
\isanewline%
}%
\SNIP{Hybrids-Paper-Statements:thm:cz-payload-inert+1-1}{%
\isa{{\isasymlbrakk}\isaconst{cz{\isacharunderscore}{\kern0pt}gprf}\ \isavar{P}{\isacharsemicolon}{\kern0pt}\ \isavar{P}\ {\isasymC}{\isasymlbrakk}\isavar{{\isasymDelta}}\ {\isasymturnstile}\ \isavar{d}{\isasymrbrakk}{\isacharsemicolon}{\kern0pt}\ {\isasymnot}\ \isaconst{zf{\isacharunderscore}{\kern0pt}syntax{\isachardot}{\kern0pt}zz{\isacharunderscore}{\kern0pt}zwf}\ {\isasymlbrace}\isaconst{roNot}{\isasymrbrace}\ {\isasymlbrace}\isaconst{roOr}{\isasymrbrace}\ {\isasymlbrace}\isaconst{roEq}{\isasymrbrace}\ {\isadigit{1}}{\isadigit{0}}\ {\isadigit{1}}{\isadigit{1}}\ \isavar{d}{\isasymrbrakk}\ {\isasymLongrightarrow}\ {\isasymexists}\isabound{w}{\isachardot}{\kern0pt}\ \isavar{d}\ {\isacharequal}{\kern0pt}\ \isaconst{trmVar}\ \isabound{w}\ \isactrlbold {\isasymor}\ \isactrlbold {\isasymnot}\isaconst{trmVar}\ \isabound{w}}%
}%
\SNIP{Hybrids-Paper-Statements:thm:cz-rd-axC+1-0}{%
\isakeywordONE{thm}\isamarkupfalse%
\ cz{\isacharunderscore}{\kern0pt}rd{\isacharunderscore}{\kern0pt}axC%
\isanewline%
}%
\SNIP{Hybrids-Paper-Statements:thm:cz-rd-axC+1-1}{%
\isa{\isaconst{cz{\isacharunderscore}{\kern0pt}rdOK}\ {\isacharparenleft}{\kern0pt}\isaconst{cz{\isacharunderscore}{\kern0pt}axIdx}\ \isavar{{\isasymphi}}{\isacharparenright}{\kern0pt}\ {\isacharparenleft}{\kern0pt}\isaconst{cz{\isacharunderscore}{\kern0pt}rel{\isacharunderscore}{\kern0pt}axC}\ \isavar{{\isasymphi}}{\isacharparenright}{\kern0pt}}%
}%
\SNIP{Hybrids-Paper-Statements:thm:cz-relS-adm+1-0}{%
\isakeywordONE{thm}\isamarkupfalse%
\ cz{\isacharunderscore}{\kern0pt}relS{\isacharunderscore}{\kern0pt}adm%
\isanewline%
}%
\SNIP{Hybrids-Paper-Statements:thm:cz-relS-adm+1-1}{%
\isa{{\isasymlbrakk}\isaconst{prf{\isacharunderscore}{\kern0pt}derives{\isachardot}{\kern0pt}valid}\ {\isacharparenleft}{\kern0pt}\isaconst{cz{\isacharunderscore}{\kern0pt}DR}\ {\isacharparenleft}{\kern0pt}\isaconst{cz{\isacharunderscore}{\kern0pt}relS{\isacharprime}{\kern0pt}}\ \isavar{wac}{\isacharparenright}{\kern0pt}{\isacharparenright}{\kern0pt}\ \isavar{P}{\isacharsemicolon}{\kern0pt}\ \isavar{P}\ {\isasymC}{\isasymlbrakk}\isavar{{\isasymGamma}}\ {\isasymturnstile}\ \isavar{c}{\isasymrbrakk}{\isacharsemicolon}{\kern0pt}\ \isaconst{zf{\isacharunderscore}{\kern0pt}syntax{\isachardot}{\kern0pt}zz{\isacharunderscore}{\kern0pt}zwf}\ {\isasymlbrace}\isaconst{roNot}{\isasymrbrace}\ {\isasymlbrace}\isaconst{roOr}{\isasymrbrace}\ {\isasymlbrace}\isaconst{roEq}{\isasymrbrace}\ {\isadigit{1}}{\isadigit{0}}\ {\isadigit{1}}{\isadigit{1}}\ \isavar{c}{\isasymrbrakk}\ {\isasymLongrightarrow}\ \isaconst{gzthm}\ \isavar{wac}\ \isavar{{\isasymGamma}}\ \isavar{c}}%
}%
\SNIP{Hybrids-Paper-Statements:thm:cz-strict-crows-exact+1-0}{%
\isakeywordONE{thm}\isamarkupfalse%
\ cz{\isacharunderscore}{\kern0pt}strict{\isacharunderscore}{\kern0pt}crows{\isacharunderscore}{\kern0pt}exact%
\isanewline%
}%
\SNIP{Hybrids-Paper-Statements:thm:cz-strict-crows-exact+1-1}{%
\isa{\isaconst{list{\isacharunderscore}{\kern0pt}all{\isadigit{2}}}\ \isaconst{cz{\isacharunderscore}{\kern0pt}rdOK}\ \isavar{Xs}\ \isavar{Rs}\ {\isasymLongrightarrow}\ \isaconst{crows{\isacharunderscore}{\kern0pt}exact}\ {\isacharparenleft}{\kern0pt}\isaconst{map}\ \isaconst{cz{\isacharunderscore}{\kern0pt}sgIdx}\ \isavar{Xs}{\isacharparenright}{\kern0pt}\ {\isacharparenleft}{\kern0pt}\isaconst{map}\ \isaconst{cz{\isacharunderscore}{\kern0pt}grd}\ \isavar{Rs}{\isacharparenright}{\kern0pt}\ \isaconst{cz{\isacharunderscore}{\kern0pt}ngd}}%
}%
\SNIP{Hybrids-Paper-Statements:thm:cz-tblFinCS-true-iff+1-0}{%
\isakeywordONE{thm}\isamarkupfalse%
\ cz{\isacharunderscore}{\kern0pt}tblFinCS{\isacharunderscore}{\kern0pt}true{\isacharunderscore}{\kern0pt}iff%
\isanewline%
}%
\SNIP{Hybrids-Paper-Statements:thm:cz-tblFinCS-true-iff+1-1}{%
\isa{\isaconst{omv}\ {\isacharparenleft}{\kern0pt}\isaconst{ConOf}\ {\isacharparenleft}{\kern0pt}\isaconst{iChkD}\ {\isacharparenleft}{\kern0pt}\isaconst{drvChkIdxG}\ \isaconst{cz{\isacharunderscore}{\kern0pt}tblFinCS}{\isacharparenright}{\kern0pt}{\isacharparenright}{\kern0pt}\ \isaconst{cz{\isacharunderscore}{\kern0pt}badE}{\isacharparenright}{\kern0pt}\ {\isasymlbrace}\isaconst{True}{\isasymrbrace}\ {\isacharequal}{\kern0pt}\ {\isacharparenleft}{\kern0pt}{\isasymnot}\ \isaconst{gzthmA}\ {\isacharparenleft}{\kern0pt}{\isasymlambda}\isabound{c}{\isachardot}{\kern0pt}\ \isabound{c}\ {\isasymnoteq}\ \isaconst{zf{\isacharunderscore}{\kern0pt}syntax{\isachardot}{\kern0pt}zf{\isacharunderscore}{\kern0pt}inf}\ {\isasymlbrace}\isaconst{roNot}{\isasymrbrace}\ {\isasymlbrace}\isaconst{roOr}{\isasymrbrace}\ {\isasymlbrace}\isaconst{roEq}{\isasymrbrace}\ {\isadigit{1}}{\isadigit{0}}\ {\isadigit{1}}{\isadigit{1}}{\isacharparenright}{\kern0pt}\ \isaconst{True}\ {\isacharbraceleft}{\kern0pt}{\isacharbar}{\kern0pt}{\isacharbar}{\kern0pt}{\isacharbraceright}{\kern0pt}\ {\isacharparenleft}{\kern0pt}\isactrlbold {\isasymnot}\isactrlbold v\isactrlsub {\isadigit{0}}\ \isactrlbold {\isacharequal}{\kern0pt}\ \isactrlbold v\isactrlsub {\isadigit{0}}{\isacharparenright}{\kern0pt}{\isacharparenright}{\kern0pt}}%
}%
\SNIP{Hybrids-Paper-Statements:thm:cz-tblS-accept-read+1-0}{%
\isakeywordONE{thm}\isamarkupfalse%
\ cz{\isacharunderscore}{\kern0pt}tblS{\isacharunderscore}{\kern0pt}accept{\isacharunderscore}{\kern0pt}read%
\isanewline%
}%
\SNIP{Hybrids-Paper-Statements:thm:cz-tblS-accept-read+1-1}{%
\isa{{\isasymemptyset}\ {\isasymturnstile}\ \isaconst{iChkD}\ {\isacharparenleft}{\kern0pt}\isaconst{drvChkIdxG}\ {\isacharparenleft}{\kern0pt}\isaconst{cz{\isacharunderscore}{\kern0pt}tblS}\ \isavar{wac}{\isacharparenright}{\kern0pt}{\isacharparenright}{\kern0pt}\ {\isacharparenleft}{\kern0pt}\isactrlbold n\isavar{L}{\isacharparenright}{\kern0pt}\ {\isacharparenleft}{\kern0pt}\isactrlbold n{\isasymlbrace}\isavar{c}{\isasymrbrace}{\isacharparenright}{\kern0pt}\ {\isasymLongrightarrow}\ {\isasymexists}\isabound{P}{\isachardot}{\kern0pt}\ \isavar{L}\ {\isacharequal}{\kern0pt}\ {\isasymlbrace}\isabound{P}{\isasymrbrace}\ {\isasymand}\ \isaconst{prf{\isacharunderscore}{\kern0pt}derives{\isachardot}{\kern0pt}proves}\ {\isacharparenleft}{\kern0pt}\isaconst{cz{\isacharunderscore}{\kern0pt}DR}\ {\isacharparenleft}{\kern0pt}\isaconst{cz{\isacharunderscore}{\kern0pt}relS{\isacharprime}{\kern0pt}}\ \isavar{wac}{\isacharparenright}{\kern0pt}{\isacharparenright}{\kern0pt}\ \isabound{P}\ {\isasymemptyset}\ \isavar{c}\ {\isasymand}\ \isaconst{cz{\isacharunderscore}{\kern0pt}gprf}\ \isabound{P}}%
}%
\SNIP{Hybrids-Paper-Statements:thm:cz-tblS-accept-thm+1-0}{%
\isakeywordONE{thm}\isamarkupfalse%
\ cz{\isacharunderscore}{\kern0pt}tblS{\isacharunderscore}{\kern0pt}accept{\isacharunderscore}{\kern0pt}thm%
\isanewline%
}%
\SNIP{Hybrids-Paper-Statements:thm:cz-tblS-accept-thm+1-1}{%
\isa{{\isasymlbrakk}{\isasymemptyset}\ {\isasymturnstile}\ \isaconst{iChkD}\ {\isacharparenleft}{\kern0pt}\isaconst{drvChkIdxG}\ {\isacharparenleft}{\kern0pt}\isaconst{cz{\isacharunderscore}{\kern0pt}tblS}\ \isavar{wac}{\isacharparenright}{\kern0pt}{\isacharparenright}{\kern0pt}\ {\isacharparenleft}{\kern0pt}\isactrlbold n\isavar{L}{\isacharparenright}{\kern0pt}\ {\isacharparenleft}{\kern0pt}\isactrlbold n{\isasymlbrace}\isavar{c}{\isasymrbrace}{\isacharparenright}{\kern0pt}{\isacharsemicolon}{\kern0pt}\ \isaconst{zf{\isacharunderscore}{\kern0pt}syntax{\isachardot}{\kern0pt}zz{\isacharunderscore}{\kern0pt}zwf}\ {\isasymlbrace}\isaconst{roNot}{\isasymrbrace}\ {\isasymlbrace}\isaconst{roOr}{\isasymrbrace}\ {\isasymlbrace}\isaconst{roEq}{\isasymrbrace}\ {\isadigit{1}}{\isadigit{0}}\ {\isadigit{1}}{\isadigit{1}}\ \isavar{c}{\isasymrbrakk}\ {\isasymLongrightarrow}\ \isaconst{gzthm}\ \isavar{wac}\ {\isacharbraceleft}{\kern0pt}{\isacharbar}{\kern0pt}{\isacharbar}{\kern0pt}{\isacharbraceright}{\kern0pt}\ \isavar{c}}%
}%
\SNIP{Hybrids-Paper-Statements:thm:cz-tblS-accepts-iff+1-0}{%
\isakeywordONE{thm}\isamarkupfalse%
\ cz{\isacharunderscore}{\kern0pt}tblS{\isacharunderscore}{\kern0pt}accepts{\isacharunderscore}{\kern0pt}iff%
\isanewline%
}%
\SNIP{Hybrids-Paper-Statements:thm:cz-tblS-accepts-iff+1-1}{%
\isa{{\isacharparenleft}{\kern0pt}{\isasymexists}\isabound{L}{\isachardot}{\kern0pt}\ {\isasymemptyset}\ {\isasymturnstile}\ \isaconst{iChkD}\ {\isacharparenleft}{\kern0pt}\isaconst{drvChkIdxG}\ {\isacharparenleft}{\kern0pt}\isaconst{cz{\isacharunderscore}{\kern0pt}tblS}\ \isavar{wac}{\isacharparenright}{\kern0pt}{\isacharparenright}{\kern0pt}\ {\isacharparenleft}{\kern0pt}\isactrlbold n\isabound{L}{\isacharparenright}{\kern0pt}\ {\isacharparenleft}{\kern0pt}\isactrlbold n{\isasymlbrace}\isavar{c}{\isasymrbrace}{\isacharparenright}{\kern0pt}{\isacharparenright}{\kern0pt}\ {\isacharequal}{\kern0pt}\ {\isacharparenleft}{\kern0pt}\isaconst{zf{\isacharunderscore}{\kern0pt}syntax{\isachardot}{\kern0pt}zz{\isacharunderscore}{\kern0pt}zwf}\ {\isasymlbrace}\isaconst{roNot}{\isasymrbrace}\ {\isasymlbrace}\isaconst{roOr}{\isasymrbrace}\ {\isasymlbrace}\isaconst{roEq}{\isasymrbrace}\ {\isadigit{1}}{\isadigit{0}}\ {\isadigit{1}}{\isadigit{1}}\ \isavar{c}\ {\isasymand}\ \isaconst{gzthm}\ \isavar{wac}\ {\isacharbraceleft}{\kern0pt}{\isacharbar}{\kern0pt}{\isacharbar}{\kern0pt}{\isacharbraceright}{\kern0pt}\ \isavar{c}\ {\isasymor}\ {\isacharparenleft}{\kern0pt}{\isasymexists}\isabound{w}{\isachardot}{\kern0pt}\ \isavar{c}\ {\isacharequal}{\kern0pt}\ \isaconst{trmVar}\ \isabound{w}\ \isactrlbold {\isasymor}\ \isactrlbold {\isasymnot}\isaconst{trmVar}\ \isabound{w}{\isacharparenright}{\kern0pt}{\isacharparenright}{\kern0pt}}%
}%
\SNIP{Hybrids-Paper-Statements:thm:cz-tblS-crows+1-0}{%
\isakeywordONE{thm}\isamarkupfalse%
\ cz{\isacharunderscore}{\kern0pt}tblS{\isacharunderscore}{\kern0pt}crows%
\isanewline%
}%
\SNIP{Hybrids-Paper-Statements:thm:cz-tblS-crows+1-1}{%
\isa{\isaconst{crows}\ {\isacharparenleft}{\kern0pt}\isaconst{cz{\isacharunderscore}{\kern0pt}tblS}\ \isavar{wac}{\isacharparenright}{\kern0pt}\ {\isacharparenleft}{\kern0pt}\isaconst{cz{\isacharunderscore}{\kern0pt}relS}\ \isavar{wac}{\isacharparenright}{\kern0pt}}%
}%
\SNIP{Hybrids-Paper-Statements:thm:dcmp-2+1-0}{%
\isakeywordONE{thm}\isamarkupfalse%
\ dcmp{\isacharunderscore}{\kern0pt}{\isadigit{2}}%
\isanewline%
}%
\SNIP{Hybrids-Paper-Statements:thm:dcmp-2+1-1}{%
\isa{{\isasymlbrakk}\isavar{{\isasymGamma}}\ {\isasymturnstile}\ \isavar{u}\ \isactrlbold N{\isacharsemicolon}{\kern0pt}\ \isavar{{\isasymGamma}}\ {\isasymturnstile}\ \isavar{v}\ \isactrlbold N{\isasymrbrakk}\ {\isasymLongrightarrow}\ \isavar{{\isasymGamma}}\ {\isasymturnstile}\ \isaconst{dcmp}\ \isactrlbold {\isasymcdot}\ {\isacharparenleft}{\kern0pt}\isactrlbold n{\isadigit{2}}{\isacharparenright}{\kern0pt}\ \isactrlbold {\isasymcdot}\ \isavar{u}\ \isactrlbold {\isasymcdot}\ \isavar{v}\ \isactrlbold {\isacharequal}{\kern0pt}\ \isavar{u}}%
}%
\SNIP{Hybrids-Paper-Statements:thm:dcmp-cmp-eq+1-0}{%
\isakeywordONE{thm}\isamarkupfalse%
\ dcmp{\isacharunderscore}{\kern0pt}cmp{\isacharunderscore}{\kern0pt}eq%
\isanewline%
}%
\SNIP{Hybrids-Paper-Statements:thm:dcmp-cmp-eq+1-1}{%
\isa{{\isasymlbrakk}\isavar{{\isasymGamma}}\ {\isasymturnstile}\ \isavar{u}\ \isactrlbold N{\isacharsemicolon}{\kern0pt}\ \isavar{{\isasymGamma}}\ {\isasymturnstile}\ \isavar{v}\ \isactrlbold N{\isasymrbrakk}\ {\isasymLongrightarrow}\ \isavar{{\isasymGamma}}\ {\isasymturnstile}\ \isaconst{dcmp}\ \isactrlbold {\isasymcdot}\ {\isacharparenleft}{\kern0pt}\isactrlbold n{\isasymlbrace}\isavar{f}{\isasymrbrace}{\isacharparenright}{\kern0pt}\ \isactrlbold {\isasymcdot}\ \isavar{u}\ \isactrlbold {\isasymcdot}\ \isavar{v}\ \isactrlbold {\isacharequal}{\kern0pt}\ \isaconst{cmp}\ \isavar{f}\ \isactrlbold {\isasymcdot}\ \isavar{u}\ \isactrlbold {\isasymcdot}\ \isavar{v}}%
}%
\SNIP{Hybrids-Paper-Statements:thm:dcmp-constCode+1-0}{%
\isakeywordONE{thm}\isamarkupfalse%
\ dcmp{\isacharunderscore}{\kern0pt}constCode%
\isanewline%
}%
\SNIP{Hybrids-Paper-Statements:thm:dcmp-constCode+1-1}{%
\isa{{\isasymlbrakk}\isavar{{\isasymGamma}}\ {\isasymturnstile}\ \isavar{c}\ \isactrlbold N{\isacharsemicolon}{\kern0pt}\ \isavar{{\isasymGamma}}\ {\isasymturnstile}\ \isavar{u}\ \isactrlbold N{\isacharsemicolon}{\kern0pt}\ \isavar{{\isasymGamma}}\ {\isasymturnstile}\ \isavar{v}\ \isactrlbold N{\isasymrbrakk}\ {\isasymLongrightarrow}\ \isavar{{\isasymGamma}}\ {\isasymturnstile}\ \isaconst{dcmp}\ \isactrlbold {\isasymcdot}\ {\isacharparenleft}{\kern0pt}\isaconst{cmp}\ \isaconst{prConstCode}\ \isactrlbold {\isasymcdot}\ \isactrlbold {\isadigit{0}}\ \isactrlbold {\isasymcdot}\ \isavar{c}{\isacharparenright}{\kern0pt}\ \isactrlbold {\isasymcdot}\ \isavar{u}\ \isactrlbold {\isasymcdot}\ \isavar{v}\ \isactrlbold {\isacharequal}{\kern0pt}\ \isavar{c}}%
}%
\SNIP{Hybrids-Paper-Statements:thm:dcmp-sub-open+1-0}{%
\isakeywordONE{thm}\isamarkupfalse%
\ dcmp{\isacharunderscore}{\kern0pt}sub{\isacharunderscore}{\kern0pt}open%
\isanewline%
}%
\SNIP{Hybrids-Paper-Statements:thm:dcmp-sub-open+1-1}{%
\isa{{\isasymlbrakk}\isavar{{\isasymGamma}}\ {\isasymturnstile}\ \isavar{g}\ \isactrlbold N{\isacharsemicolon}{\kern0pt}\ \isavar{{\isasymGamma}}\ {\isasymturnstile}\ \isavar{h{\isadigit{1}}{\isachardot}{\kern0pt}{\isadigit{0}}}\ \isactrlbold N{\isacharsemicolon}{\kern0pt}\ \isavar{{\isasymGamma}}\ {\isasymturnstile}\ \isavar{h{\isadigit{2}}{\isachardot}{\kern0pt}{\isadigit{0}}}\ \isactrlbold N{\isacharsemicolon}{\kern0pt}\ \isavar{{\isasymGamma}}\ {\isasymturnstile}\ \isaconst{dcmp}\ \isactrlbold {\isasymcdot}\ \isavar{h{\isadigit{1}}{\isachardot}{\kern0pt}{\isadigit{0}}}\ \isactrlbold {\isasymcdot}\ \isavar{u}\ \isactrlbold {\isasymcdot}\ \isavar{v}\ \isactrlbold {\isacharequal}{\kern0pt}\ \isavar{a}{\isacharsemicolon}{\kern0pt}\ \isavar{{\isasymGamma}}\ {\isasymturnstile}\ \isaconst{dcmp}\ \isactrlbold {\isasymcdot}\ \isavar{h{\isadigit{2}}{\isachardot}{\kern0pt}{\isadigit{0}}}\ \isactrlbold {\isasymcdot}\ \isavar{u}\ \isactrlbold {\isasymcdot}\ \isavar{v}\ \isactrlbold {\isacharequal}{\kern0pt}\ \isavar{b}{\isacharsemicolon}{\kern0pt}\ \isavar{{\isasymGamma}}\ {\isasymturnstile}\ \isaconst{dcmp}\ \isactrlbold {\isasymcdot}\ \isavar{g}\ \isactrlbold {\isasymcdot}\ \isavar{a}\ \isactrlbold {\isasymcdot}\ \isavar{b}\ \isactrlbold {\isacharequal}{\kern0pt}\ \isavar{d}{\isasymrbrakk}\ {\isasymLongrightarrow}\ \isavar{{\isasymGamma}}\ {\isasymturnstile}\ \isaconst{dcmp}\ \isactrlbold {\isasymcdot}\ \isaconst{subCode}\ \isavar{g}\ \isavar{h{\isadigit{1}}{\isachardot}{\kern0pt}{\isadigit{0}}}\ \isavar{h{\isadigit{2}}{\isachardot}{\kern0pt}{\isadigit{0}}}\ \isactrlbold {\isasymcdot}\ \isavar{u}\ \isactrlbold {\isasymcdot}\ \isavar{v}\ \isactrlbold {\isacharequal}{\kern0pt}\ \isavar{d}}%
}%
\SNIP{Hybrids-Paper-Statements:thm:df-canon-N+1-0}{%
\isakeywordONE{thm}\isamarkupfalse%
\ df{\isacharunderscore}{\kern0pt}canon{\isacharunderscore}{\kern0pt}N%
\isanewline%
}%
\SNIP{Hybrids-Paper-Statements:thm:df-canon-N+1-1}{%
\isa{{\isasymemptyset}\ {\isasymturnstile}\ \isaconst{dper}\ \isaconst{DN}\ \isavar{c}\ \isavar{c}\ {\isasymLongrightarrow}\ {\isasymexists}\isabound{n}{\isachardot}{\kern0pt}\ {\isasymemptyset}\ {\isasymturnstile}\ \isaconst{cmVal}\ \isavar{c}\ {\isacharparenleft}{\kern0pt}\isactrlbold n\isabound{n}{\isacharparenright}{\kern0pt}}%
}%
\SNIP{Hybrids-Paper-Statements:thm:df-canon-N-unique+1-0}{%
\isakeywordONE{thm}\isamarkupfalse%
\ df{\isacharunderscore}{\kern0pt}canon{\isacharunderscore}{\kern0pt}N{\isacharunderscore}{\kern0pt}unique%
\isanewline%
}%
\SNIP{Hybrids-Paper-Statements:thm:df-canon-N-unique+1-1}{%
\isa{{\isasymlbrakk}{\isasymemptyset}\ {\isasymturnstile}\ \isavar{c}\ \isactrlbold N{\isacharsemicolon}{\kern0pt}\ {\isasymemptyset}\ {\isasymturnstile}\ \isaconst{cmVal}\ \isavar{c}\ {\isacharparenleft}{\kern0pt}\isactrlbold n\isavar{a}{\isacharparenright}{\kern0pt}{\isacharsemicolon}{\kern0pt}\ {\isasymemptyset}\ {\isasymturnstile}\ \isaconst{cmVal}\ \isavar{c}\ {\isacharparenleft}{\kern0pt}\isactrlbold n\isavar{b}{\isacharparenright}{\kern0pt}{\isasymrbrakk}\ {\isasymLongrightarrow}\ \isavar{a}\ {\isacharequal}{\kern0pt}\ \isavar{b}}%
}%
\SNIP{Hybrids-Paper-Statements:thm:df-sat+1-0}{%
\isakeywordONE{thm}\isamarkupfalse%
\ df{\isacharunderscore}{\kern0pt}sat%
\isanewline%
}%
\SNIP{Hybrids-Paper-Statements:thm:df-sat+1-1}{%
\isa{{\isasymlbrakk}\isavar{{\isasymGamma}}\ {\isasymturnstile}\ \isaconst{dfJn}\ \isavar{x}\ \isavar{x{\isacharprime}{\kern0pt}}{\isacharsemicolon}{\kern0pt}\ \isavar{{\isasymGamma}}\ {\isasymturnstile}\ \isaconst{dfJn}\ \isavar{y}\ \isavar{y{\isacharprime}{\kern0pt}}{\isacharsemicolon}{\kern0pt}\ \isavar{{\isasymGamma}}\ {\isasymturnstile}\ \isaconst{dper}\ \isavar{B}\ \isavar{x{\isacharprime}{\kern0pt}}\ \isavar{y{\isacharprime}{\kern0pt}}{\isacharsemicolon}{\kern0pt}\ \isavar{{\isasymGamma}}\ {\isasymturnstile}\ \isavar{x}\ \isactrlbold N{\isacharsemicolon}{\kern0pt}\ \isavar{{\isasymGamma}}\ {\isasymturnstile}\ \isavar{y}\ \isactrlbold N{\isacharsemicolon}{\kern0pt}\ \isavar{{\isasymGamma}}\ {\isasymturnstile}\ \isavar{x{\isacharprime}{\kern0pt}}\ \isactrlbold N{\isacharsemicolon}{\kern0pt}\ \isavar{{\isasymGamma}}\ {\isasymturnstile}\ \isavar{y{\isacharprime}{\kern0pt}}\ \isactrlbold N{\isasymrbrakk}\ {\isasymLongrightarrow}\ \isavar{{\isasymGamma}}\ {\isasymturnstile}\ \isaconst{dper}\ \isavar{B}\ \isavar{x}\ \isavar{y}}%
}%
\SNIP{Hybrids-Paper-Statements:thm:df-sym+1-0}{%
\isakeywordONE{thm}\isamarkupfalse%
\ df{\isacharunderscore}{\kern0pt}sym%
\isanewline%
}%
\SNIP{Hybrids-Paper-Statements:thm:df-sym+1-1}{%
\isa{{\isasymlbrakk}\isavar{{\isasymGamma}}\ {\isasymturnstile}\ \isaconst{dper}\ \isavar{B}\ \isavar{x}\ \isavar{y}{\isacharsemicolon}{\kern0pt}\ \isavar{{\isasymGamma}}\ {\isasymturnstile}\ \isavar{x}\ \isactrlbold N{\isacharsemicolon}{\kern0pt}\ \isavar{{\isasymGamma}}\ {\isasymturnstile}\ \isavar{y}\ \isactrlbold N{\isasymrbrakk}\ {\isasymLongrightarrow}\ \isavar{{\isasymGamma}}\ {\isasymturnstile}\ \isaconst{dper}\ \isavar{B}\ \isavar{y}\ \isavar{x}}%
}%
\SNIP{Hybrids-Paper-Statements:thm:df-trans+1-0}{%
\isakeywordONE{thm}\isamarkupfalse%
\ df{\isacharunderscore}{\kern0pt}trans%
\isanewline%
}%
\SNIP{Hybrids-Paper-Statements:thm:df-trans+1-1}{%
\isa{{\isasymlbrakk}\isavar{{\isasymGamma}}\ {\isasymturnstile}\ \isaconst{dper}\ \isavar{B}\ \isavar{x}\ \isavar{y}{\isacharsemicolon}{\kern0pt}\ \isavar{{\isasymGamma}}\ {\isasymturnstile}\ \isaconst{dper}\ \isavar{B}\ \isavar{y}\ \isavar{z}{\isacharsemicolon}{\kern0pt}\ \isavar{{\isasymGamma}}\ {\isasymturnstile}\ \isavar{x}\ \isactrlbold N{\isacharsemicolon}{\kern0pt}\ \isavar{{\isasymGamma}}\ {\isasymturnstile}\ \isavar{y}\ \isactrlbold N{\isacharsemicolon}{\kern0pt}\ \isavar{{\isasymGamma}}\ {\isasymturnstile}\ \isavar{z}\ \isactrlbold N{\isasymrbrakk}\ {\isasymLongrightarrow}\ \isavar{{\isasymGamma}}\ {\isasymturnstile}\ \isaconst{dper}\ \isavar{B}\ \isavar{x}\ \isavar{z}}%
}%
\SNIP{Hybrids-Paper-Statements:thm:fc-acc-B+1-0}{%
\isakeywordONE{thm}\isamarkupfalse%
\ fc{\isacharunderscore}{\kern0pt}acc{\isacharunderscore}{\kern0pt}B%
\isanewline%
}%
\SNIP{Hybrids-Paper-Statements:thm:fc-acc-B+1-1}{%
\isa{\isavar{{\isasymDelta}}\ {\isasymturnstile}\ \isavar{x}\ \isactrlbold N\ {\isasymLongrightarrow}\ \isavar{{\isasymDelta}}\ {\isasymturnstile}\ \isaconst{cmp}\ {\isacharparenleft}{\kern0pt}\isaconst{validChkD}\ \isavar{Dt}{\isacharparenright}{\kern0pt}\ \isactrlbold {\isasymcdot}\ \isavar{x}\ \isactrlbold {\isasymcdot}\ \isavar{x}\ \isactrlbold {\isacharequal}{\kern0pt}\ \isactrlbold n\isaconst{Suc}\ {\isadigit{0}}\ \isactrlbold B}%
}%
\SNIP{Hybrids-Paper-Statements:thm:fc-nest-nil+1-0}{%
\isakeywordONE{thm}\isamarkupfalse%
\ fc{\isacharunderscore}{\kern0pt}nest{\isacharunderscore}{\kern0pt}nil%
\isanewline%
}%
\SNIP{Hybrids-Paper-Statements:thm:fc-nest-nil+1-1}{%
\isa{{\isasymlbrakk}\isavar{{\isasymDelta}}\ {\isasymturnstile}\ \isavar{k}\ \isactrlbold N{\isacharsemicolon}{\kern0pt}\ \isavar{{\isasymDelta}}\ {\isasymturnstile}\ \isaconst{cmp}\ {\isacharparenleft}{\kern0pt}\isaconst{orNestIdx}\ {\isacharbrackleft}{\kern0pt}{\isacharbrackright}{\kern0pt}{\isacharparenright}{\kern0pt}\ \isactrlbold {\isasymcdot}\ \isaconst{cpPair}\ {\isacharparenleft}{\kern0pt}\isaconst{cpSnd}\ \isavar{k}{\isacharparenright}{\kern0pt}\ {\isacharparenleft}{\kern0pt}\isaconst{cpFst}\ {\isacharparenleft}{\kern0pt}\isaconst{cpFst}\ \isavar{k}{\isacharparenright}{\kern0pt}{\isacharparenright}{\kern0pt}\ \isactrlbold {\isasymcdot}\ \isaconst{cpSnd}\ {\isacharparenleft}{\kern0pt}\isaconst{cpFst}\ \isavar{k}{\isacharparenright}{\kern0pt}\ \isactrlbold {\isasymnoteq}\ \isactrlbold {\isadigit{0}}{\isacharsemicolon}{\kern0pt}\ \isaconst{wft}\ \isavar{c}{\isasymrbrakk}\ {\isasymLongrightarrow}\ \isavar{{\isasymDelta}}\ {\isasymturnstile}\ \isavar{c}}%
}%
\SNIP{Hybrids-Paper-Statements:thm:fc-nest-split+1-0}{%
\isakeywordONE{thm}\isamarkupfalse%
\ fc{\isacharunderscore}{\kern0pt}nest{\isacharunderscore}{\kern0pt}split%
\isanewline%
}%
\SNIP{Hybrids-Paper-Statements:thm:fc-nest-split+1-1}{%
\isa{{\isasymlbrakk}\isavar{{\isasymDelta}}\ {\isasymturnstile}\ \isavar{k}\ \isactrlbold N{\isacharsemicolon}{\kern0pt}\ \isavar{{\isasymDelta}}\ {\isasymturnstile}\ \isaconst{cmp}\ {\isacharparenleft}{\kern0pt}\isaconst{orNestIdx}\ {\isacharparenleft}{\kern0pt}\isavar{E}\ {\isacharhash}{\kern0pt}\ \isavar{Es}{\isacharparenright}{\kern0pt}{\isacharparenright}{\kern0pt}\ \isactrlbold {\isasymcdot}\ \isaconst{cpPair}\ {\isacharparenleft}{\kern0pt}\isaconst{cpSnd}\ \isavar{k}{\isacharparenright}{\kern0pt}\ {\isacharparenleft}{\kern0pt}\isaconst{cpFst}\ {\isacharparenleft}{\kern0pt}\isaconst{cpFst}\ \isavar{k}{\isacharparenright}{\kern0pt}{\isacharparenright}{\kern0pt}\ \isactrlbold {\isasymcdot}\ \isaconst{cpSnd}\ {\isacharparenleft}{\kern0pt}\isaconst{cpFst}\ \isavar{k}{\isacharparenright}{\kern0pt}\ \isactrlbold {\isasymnoteq}\ \isactrlbold {\isadigit{0}}{\isasymrbrakk}\ {\isasymLongrightarrow}\ \isavar{{\isasymDelta}}\ {\isasymturnstile}\ \isaconst{cmp}\ \isavar{E}\ \isactrlbold {\isasymcdot}\ \isaconst{cpPair}\ {\isacharparenleft}{\kern0pt}\isaconst{cpSnd}\ \isavar{k}{\isacharparenright}{\kern0pt}\ {\isacharparenleft}{\kern0pt}\isaconst{cpFst}\ {\isacharparenleft}{\kern0pt}\isaconst{cpFst}\ \isavar{k}{\isacharparenright}{\kern0pt}{\isacharparenright}{\kern0pt}\ \isactrlbold {\isasymcdot}\ \isaconst{cpSnd}\ {\isacharparenleft}{\kern0pt}\isaconst{cpFst}\ \isavar{k}{\isacharparenright}{\kern0pt}\ \isactrlbold {\isasymnoteq}\ \isactrlbold {\isadigit{0}}\ \isactrlbold {\isasymor}\ \isaconst{cmp}\ {\isacharparenleft}{\kern0pt}\isaconst{orNestIdx}\ \isavar{Es}{\isacharparenright}{\kern0pt}\ \isactrlbold {\isasymcdot}\ \isaconst{cpPair}\ {\isacharparenleft}{\kern0pt}\isaconst{cpSnd}\ \isavar{k}{\isacharparenright}{\kern0pt}\ {\isacharparenleft}{\kern0pt}\isaconst{cpFst}\ {\isacharparenleft}{\kern0pt}\isaconst{cpFst}\ \isavar{k}{\isacharparenright}{\kern0pt}{\isacharparenright}{\kern0pt}\ \isactrlbold {\isasymcdot}\ \isaconst{cpSnd}\ {\isacharparenleft}{\kern0pt}\isaconst{cpFst}\ \isavar{k}{\isacharparenright}{\kern0pt}\ \isactrlbold {\isasymnoteq}\ \isactrlbold {\isadigit{0}}}%
}%
\SNIP{Hybrids-Paper-Statements:thm:fix-step+1-0}{%
\isakeywordONE{thm}\isamarkupfalse%
\ fix{\isacharunderscore}{\kern0pt}step%
\isanewline%
}%
\SNIP{Hybrids-Paper-Statements:thm:fix-step+1-1}{%
\isa{\isaconst{wft}\ \isavar{f}\ {\isasymLongrightarrow}\ \isaconst{hstep}\ {\isacharparenleft}{\kern0pt}\isaconst{trmFix}\ \isavar{f}{\isacharparenright}{\kern0pt}\ {\isacharparenleft}{\kern0pt}\isavar{f}\ \isactrlbold {\isasymcdot}\ \isaconst{trmFix}\ \isavar{f}{\isacharparenright}{\kern0pt}}%
}%
\SNIP{Hybrids-Paper-Statements:thm:gapSub-self-free+1-0}{%
\isakeywordONE{thm}\isamarkupfalse%
\ gapSub{\isacharunderscore}{\kern0pt}self{\isacharunderscore}{\kern0pt}free%
\isanewline%
}%
\SNIP{Hybrids-Paper-Statements:thm:gapSub-self-free+1-1}{%
\isa{\isavar{{\isasymGamma}}\ {\isasymturnstile}\ \isavar{u}\ \isactrlbold N\ {\isasymLongrightarrow}\ \isavar{{\isasymGamma}}\ {\isasymturnstile}\ \isaconst{gapSub}\ \isavar{u}\ \isavar{u}\ \isactrlbold {\isacharequal}{\kern0pt}\ \isactrlbold {\isadigit{0}}}%
}%
\SNIP{Hybrids-Paper-Statements:thm:gfold-hq-iChkD+1-0}{%
\isakeywordONE{thm}\isamarkupfalse%
\ gfold{\isacharunderscore}{\kern0pt}hq{\isacharunderscore}{\kern0pt}iChkD%
\isanewline%
}%
\SNIP{Hybrids-Paper-Statements:thm:gfold-hq-iChkD+1-1}{%
\isa{{\isasymlbrakk}\isavar{{\isasymGamma}}\ {\isasymturnstile}\ \isavar{p}\ \isactrlbold N{\isacharsemicolon}{\kern0pt}\ \isavar{{\isasymGamma}}\ {\isasymturnstile}\ \isavar{c}\ \isactrlbold N{\isasymrbrakk}\ {\isasymLongrightarrow}\ \isavar{{\isasymGamma}}\ {\isasymturnstile}\ \isaconst{iChkD}\ \isavar{Dt}\ \isavar{p}\ \isavar{c}\ \isactrlbold B}%
}%
\SNIP{Hybrids-Paper-Statements:thm:gfold-root-rga+1-0}{%
\isakeywordONE{thm}\isamarkupfalse%
\ gfold{\isacharunderscore}{\kern0pt}root{\isacharunderscore}{\kern0pt}rga%
\isanewline%
}%
\SNIP{Hybrids-Paper-Statements:thm:gfold-root-rga+1-1}{%
\isa{{\isasymlbrakk}\isavar{{\isasymGamma}}\ {\isasymturnstile}\ \isavar{p}\ \isactrlbold N{\isacharsemicolon}{\kern0pt}\ \isavar{{\isasymGamma}}\ {\isasymturnstile}\ \isaconst{iChkD}\ \isavar{Dt}\ \isavar{p}\ \isavar{c}{\isasymrbrakk}\ {\isasymLongrightarrow}\ \isavar{{\isasymGamma}}\ {\isasymturnstile}\ \isaconst{cmp}\ {\isacharparenleft}{\kern0pt}\isaconst{validChkD}\ \isavar{Dt}{\isacharparenright}{\kern0pt}\ \isactrlbold {\isasymcdot}\ \isavar{p}\ \isactrlbold {\isasymcdot}\ \isavar{p}\ \isactrlbold {\isacharequal}{\kern0pt}\ \isactrlbold n\isaconst{Suc}\ {\isadigit{0}}\isasep\isanewline%
}%
\SNIP{Hybrids-Paper-Statements:thm:gfold-root-rga+1-2}{%
{\isasymlbrakk}\isavar{{\isasymGamma}}\ {\isasymturnstile}\ \isavar{p}\ \isactrlbold N{\isacharsemicolon}{\kern0pt}\ \isavar{{\isasymGamma}}\ {\isasymturnstile}\ \isaconst{iChkD}\ \isavar{Dt}\ \isavar{p}\ \isavar{c}{\isasymrbrakk}\ {\isasymLongrightarrow}\ \isavar{{\isasymGamma}}\ {\isasymturnstile}\ \isaconst{cpFst}\ {\isacharparenleft}{\kern0pt}\isaconst{trmPredR}\ \isavar{p}{\isacharparenright}{\kern0pt}\ \isactrlbold N\isasep\isanewline%
}%
\SNIP{Hybrids-Paper-Statements:thm:gfold-root-rga+1-3}{%
{\isasymlbrakk}\isavar{{\isasymGamma}}\ {\isasymturnstile}\ \isavar{p}\ \isactrlbold N{\isacharsemicolon}{\kern0pt}\ \isavar{{\isasymGamma}}\ {\isasymturnstile}\ \isaconst{iChkD}\ \isavar{Dt}\ \isavar{p}\ \isavar{c}{\isasymrbrakk}\ {\isasymLongrightarrow}\ \isavar{{\isasymGamma}}\ {\isasymturnstile}\ \isaconst{gapSub}\ {\isacharparenleft}{\kern0pt}\isactrlbold S\ \isactrlbold {\isadigit{0}}{\isacharparenright}{\kern0pt}\ {\isacharparenleft}{\kern0pt}\isaconst{cmp}\ \isaconst{length{\isacharunderscore}{\kern0pt}encIdx}\ \isactrlbold {\isasymcdot}\ \isavar{p}\ \isactrlbold {\isasymcdot}\ \isavar{p}{\isacharparenright}{\kern0pt}\ \isactrlbold {\isacharequal}{\kern0pt}\ \isactrlbold {\isadigit{0}}\isasep\isanewline%
}%
\SNIP{Hybrids-Paper-Statements:thm:gfold-root-rga+1-4}{%
{\isasymlbrakk}\isavar{{\isasymGamma}}\ {\isasymturnstile}\ \isavar{p}\ \isactrlbold N{\isacharsemicolon}{\kern0pt}\ \isavar{{\isasymGamma}}\ {\isasymturnstile}\ \isaconst{iChkD}\ \isavar{Dt}\ \isavar{p}\ \isavar{c}{\isasymrbrakk}\ {\isasymLongrightarrow}\ \isavar{{\isasymGamma}}\ {\isasymturnstile}\ \isaconst{lstIdx}\ \isavar{p}\ \isactrlbold {\isadigit{0}}\ \isactrlbold {\isacharequal}{\kern0pt}\ \isaconst{cpFst}\ {\isacharparenleft}{\kern0pt}\isaconst{trmPredR}\ \isavar{p}{\isacharparenright}{\kern0pt}\isasep\isanewline%
}%
\SNIP{Hybrids-Paper-Statements:thm:gfold-root-rga+1-5}{%
{\isasymlbrakk}\isavar{{\isasymGamma}}\ {\isasymturnstile}\ \isavar{p}\ \isactrlbold N{\isacharsemicolon}{\kern0pt}\ \isavar{{\isasymGamma}}\ {\isasymturnstile}\ \isaconst{iChkD}\ \isavar{Dt}\ \isavar{p}\ \isavar{c}{\isasymrbrakk}\ {\isasymLongrightarrow}\ \isavar{{\isasymGamma}}\ {\isasymturnstile}\ \isaconst{cmp}\ \isaconst{length{\isacharunderscore}{\kern0pt}encIdx}\ \isactrlbold {\isasymcdot}\ \isaconst{cpFst}\ {\isacharparenleft}{\kern0pt}\isaconst{cpFst}\ {\isacharparenleft}{\kern0pt}\isaconst{trmPredR}\ \isavar{p}{\isacharparenright}{\kern0pt}{\isacharparenright}{\kern0pt}\ \isactrlbold {\isasymcdot}\ \isaconst{cpFst}\ {\isacharparenleft}{\kern0pt}\isaconst{cpFst}\ {\isacharparenleft}{\kern0pt}\isaconst{trmPredR}\ \isavar{p}{\isacharparenright}{\kern0pt}{\isacharparenright}{\kern0pt}\ \isactrlbold {\isacharequal}{\kern0pt}\ \isactrlbold {\isadigit{0}}\isasep\isanewline%
}%
\SNIP{Hybrids-Paper-Statements:thm:gfold-root-rga+1-6}{%
{\isasymlbrakk}\isavar{{\isasymGamma}}\ {\isasymturnstile}\ \isavar{p}\ \isactrlbold N{\isacharsemicolon}{\kern0pt}\ \isavar{{\isasymGamma}}\ {\isasymturnstile}\ \isaconst{iChkD}\ \isavar{Dt}\ \isavar{p}\ \isavar{c}{\isasymrbrakk}\ {\isasymLongrightarrow}\ \isavar{{\isasymGamma}}\ {\isasymturnstile}\ \isaconst{cpSnd}\ {\isacharparenleft}{\kern0pt}\isaconst{cpFst}\ {\isacharparenleft}{\kern0pt}\isaconst{trmPredR}\ \isavar{p}{\isacharparenright}{\kern0pt}{\isacharparenright}{\kern0pt}\ \isactrlbold {\isacharequal}{\kern0pt}\ \isavar{c}}%
}%
\SNIP{Hybrids-Paper-Statements:thm:gfold-split+1-0}{%
\isakeywordONE{thm}\isamarkupfalse%
\ gfold{\isacharunderscore}{\kern0pt}split%
\isanewline%
}%
\SNIP{Hybrids-Paper-Statements:thm:gfold-split+1-1}{%
\isa{{\isasymlbrakk}\isavar{{\isasymGamma}}\ {\isasymturnstile}\ \isavar{x}\ \isactrlbold N{\isacharsemicolon}{\kern0pt}\ \isavar{{\isasymGamma}}\ {\isasymturnstile}\ \isaconst{cmp}\ {\isacharparenleft}{\kern0pt}\isaconst{validChkD}\ \isavar{Dt}{\isacharparenright}{\kern0pt}\ \isactrlbold {\isasymcdot}\ \isavar{x}\ \isactrlbold {\isasymcdot}\ \isavar{x}\ \isactrlbold {\isacharequal}{\kern0pt}\ \isactrlbold n\isaconst{Suc}\ {\isadigit{0}}{\isacharsemicolon}{\kern0pt}\ \isavar{{\isasymGamma}}\ {\isasymturnstile}\ \isavar{x}\ \isactrlbold {\isacharequal}{\kern0pt}\ \isactrlbold S\ \isaconst{trmPredR}\ \isavar{x}{\isasymrbrakk}\ {\isasymLongrightarrow}\ \isavar{{\isasymGamma}}\ {\isasymturnstile}\ \isaconst{trmPredR}\ \isavar{x}\ \isactrlbold N\isasep\isanewline%
}%
\SNIP{Hybrids-Paper-Statements:thm:gfold-split+1-2}{%
{\isasymlbrakk}\isavar{{\isasymGamma}}\ {\isasymturnstile}\ \isavar{x}\ \isactrlbold N{\isacharsemicolon}{\kern0pt}\ \isavar{{\isasymGamma}}\ {\isasymturnstile}\ \isaconst{cmp}\ {\isacharparenleft}{\kern0pt}\isaconst{validChkD}\ \isavar{Dt}{\isacharparenright}{\kern0pt}\ \isactrlbold {\isasymcdot}\ \isavar{x}\ \isactrlbold {\isasymcdot}\ \isavar{x}\ \isactrlbold {\isacharequal}{\kern0pt}\ \isactrlbold n\isaconst{Suc}\ {\isadigit{0}}{\isacharsemicolon}{\kern0pt}\ \isavar{{\isasymGamma}}\ {\isasymturnstile}\ \isavar{x}\ \isactrlbold {\isacharequal}{\kern0pt}\ \isactrlbold S\ \isaconst{trmPredR}\ \isavar{x}{\isasymrbrakk}\ {\isasymLongrightarrow}\ \isavar{{\isasymGamma}}\ {\isasymturnstile}\ \isaconst{cmp}\ \isavar{Dt}\ \isactrlbold {\isasymcdot}\ \isaconst{cpPair}\ {\isacharparenleft}{\kern0pt}\isaconst{cpSnd}\ {\isacharparenleft}{\kern0pt}\isaconst{trmPredR}\ \isavar{x}{\isacharparenright}{\kern0pt}{\isacharparenright}{\kern0pt}\ {\isacharparenleft}{\kern0pt}\isaconst{cpFst}\ {\isacharparenleft}{\kern0pt}\isaconst{cpFst}\ {\isacharparenleft}{\kern0pt}\isaconst{trmPredR}\ \isavar{x}{\isacharparenright}{\kern0pt}{\isacharparenright}{\kern0pt}{\isacharparenright}{\kern0pt}\ \isactrlbold {\isasymcdot}\ \isaconst{cpSnd}\ {\isacharparenleft}{\kern0pt}\isaconst{cpFst}\ {\isacharparenleft}{\kern0pt}\isaconst{trmPredR}\ \isavar{x}{\isacharparenright}{\kern0pt}{\isacharparenright}{\kern0pt}\ \isactrlbold {\isasymnoteq}\ \isactrlbold {\isadigit{0}}\isasep\isanewline%
}%
\SNIP{Hybrids-Paper-Statements:thm:gfold-split+1-3}{%
{\isasymlbrakk}\isavar{{\isasymGamma}}\ {\isasymturnstile}\ \isavar{x}\ \isactrlbold N{\isacharsemicolon}{\kern0pt}\ \isavar{{\isasymGamma}}\ {\isasymturnstile}\ \isaconst{cmp}\ {\isacharparenleft}{\kern0pt}\isaconst{validChkD}\ \isavar{Dt}{\isacharparenright}{\kern0pt}\ \isactrlbold {\isasymcdot}\ \isavar{x}\ \isactrlbold {\isasymcdot}\ \isavar{x}\ \isactrlbold {\isacharequal}{\kern0pt}\ \isactrlbold n\isaconst{Suc}\ {\isadigit{0}}{\isacharsemicolon}{\kern0pt}\ \isavar{{\isasymGamma}}\ {\isasymturnstile}\ \isavar{x}\ \isactrlbold {\isacharequal}{\kern0pt}\ \isactrlbold S\ \isaconst{trmPredR}\ \isavar{x}{\isasymrbrakk}\ {\isasymLongrightarrow}\ \isavar{{\isasymGamma}}\ {\isasymturnstile}\ \isaconst{cmp}\ {\isacharparenleft}{\kern0pt}\isaconst{validChkD}\ \isavar{Dt}{\isacharparenright}{\kern0pt}\ \isactrlbold {\isasymcdot}\ \isaconst{cpSnd}\ {\isacharparenleft}{\kern0pt}\isaconst{trmPredR}\ \isavar{x}{\isacharparenright}{\kern0pt}\ \isactrlbold {\isasymcdot}\ \isaconst{cpSnd}\ {\isacharparenleft}{\kern0pt}\isaconst{trmPredR}\ \isavar{x}{\isacharparenright}{\kern0pt}\ \isactrlbold {\isacharequal}{\kern0pt}\ \isactrlbold n\isaconst{Suc}\ {\isadigit{0}}\isasep\isanewline%
}%
\SNIP{Hybrids-Paper-Statements:thm:gfold-split+1-4}{%
{\isasymlbrakk}\isavar{{\isasymGamma}}\ {\isasymturnstile}\ \isavar{x}\ \isactrlbold N{\isacharsemicolon}{\kern0pt}\ \isavar{{\isasymGamma}}\ {\isasymturnstile}\ \isaconst{cmp}\ {\isacharparenleft}{\kern0pt}\isaconst{validChkD}\ \isavar{Dt}{\isacharparenright}{\kern0pt}\ \isactrlbold {\isasymcdot}\ \isavar{x}\ \isactrlbold {\isasymcdot}\ \isavar{x}\ \isactrlbold {\isacharequal}{\kern0pt}\ \isactrlbold n\isaconst{Suc}\ {\isadigit{0}}{\isacharsemicolon}{\kern0pt}\ \isavar{{\isasymGamma}}\ {\isasymturnstile}\ \isavar{x}\ \isactrlbold {\isacharequal}{\kern0pt}\ \isactrlbold S\ \isaconst{trmPredR}\ \isavar{x}{\isasymrbrakk}\ {\isasymLongrightarrow}\ \isavar{{\isasymGamma}}\ {\isasymturnstile}\ \isaconst{gapSub}\ {\isacharparenleft}{\kern0pt}\isactrlbold S\ \isaconst{cpSnd}\ {\isacharparenleft}{\kern0pt}\isaconst{trmPredR}\ \isavar{x}{\isacharparenright}{\kern0pt}{\isacharparenright}{\kern0pt}\ \isavar{x}\ \isactrlbold {\isacharequal}{\kern0pt}\ \isactrlbold {\isadigit{0}}\isasep\isanewline%
}%
\SNIP{Hybrids-Paper-Statements:thm:gfold-split+1-5}{%
{\isasymlbrakk}\isavar{{\isasymGamma}}\ {\isasymturnstile}\ \isavar{x}\ \isactrlbold N{\isacharsemicolon}{\kern0pt}\ \isavar{{\isasymGamma}}\ {\isasymturnstile}\ \isaconst{cmp}\ {\isacharparenleft}{\kern0pt}\isaconst{validChkD}\ \isavar{Dt}{\isacharparenright}{\kern0pt}\ \isactrlbold {\isasymcdot}\ \isavar{x}\ \isactrlbold {\isasymcdot}\ \isavar{x}\ \isactrlbold {\isacharequal}{\kern0pt}\ \isactrlbold n\isaconst{Suc}\ {\isadigit{0}}{\isacharsemicolon}{\kern0pt}\ \isavar{{\isasymGamma}}\ {\isasymturnstile}\ \isavar{x}\ \isactrlbold {\isacharequal}{\kern0pt}\ \isactrlbold S\ \isaconst{trmPredR}\ \isavar{x}{\isasymrbrakk}\ {\isasymLongrightarrow}\ \isavar{{\isasymGamma}}\ {\isasymturnstile}\ \isaconst{cmp}\ {\isacharparenleft}{\kern0pt}\isaconst{validChkD}\ \isavar{Dt}{\isacharparenright}{\kern0pt}\ \isactrlbold {\isasymcdot}\ {\isacharparenleft}{\kern0pt}\isactrlbold S\ \isaconst{trmPredR}\ \isavar{x}{\isacharparenright}{\kern0pt}\ \isactrlbold {\isasymcdot}\ {\isacharparenleft}{\kern0pt}\isactrlbold S\ \isaconst{trmPredR}\ \isavar{x}{\isacharparenright}{\kern0pt}\ \isactrlbold {\isacharequal}{\kern0pt}\ \isactrlbold n\isaconst{Suc}\ {\isadigit{0}}\isasep\isanewline%
}%
\SNIP{Hybrids-Paper-Statements:thm:gfold-split+1-6}{%
{\isasymlbrakk}\isavar{{\isasymGamma}}\ {\isasymturnstile}\ \isavar{x}\ \isactrlbold N{\isacharsemicolon}{\kern0pt}\ \isavar{{\isasymGamma}}\ {\isasymturnstile}\ \isaconst{cmp}\ {\isacharparenleft}{\kern0pt}\isaconst{validChkD}\ \isavar{Dt}{\isacharparenright}{\kern0pt}\ \isactrlbold {\isasymcdot}\ \isavar{x}\ \isactrlbold {\isasymcdot}\ \isavar{x}\ \isactrlbold {\isacharequal}{\kern0pt}\ \isactrlbold n\isaconst{Suc}\ {\isadigit{0}}{\isacharsemicolon}{\kern0pt}\ \isavar{{\isasymGamma}}\ {\isasymturnstile}\ \isavar{x}\ \isactrlbold {\isacharequal}{\kern0pt}\ \isactrlbold S\ \isaconst{trmPredR}\ \isavar{x}{\isasymrbrakk}\ {\isasymLongrightarrow}\ \isavar{{\isasymGamma}}\ {\isasymturnstile}\ \isavar{x}\ \isactrlbold {\isacharequal}{\kern0pt}\ \isaconst{lstCons}\ {\isacharparenleft}{\kern0pt}\isaconst{cpFst}\ {\isacharparenleft}{\kern0pt}\isaconst{trmPredR}\ \isavar{x}{\isacharparenright}{\kern0pt}{\isacharparenright}{\kern0pt}\ {\isacharparenleft}{\kern0pt}\isaconst{cpSnd}\ {\isacharparenleft}{\kern0pt}\isaconst{trmPredR}\ \isavar{x}{\isacharparenright}{\kern0pt}{\isacharparenright}{\kern0pt}}%
}%
\SNIP{Hybrids-Paper-Statements:thm:gi-consistent-gsem+1-0}{%
\isakeywordONE{thm}\isamarkupfalse%
\ gi{\isacharunderscore}{\kern0pt}consistent{\isacharunderscore}{\kern0pt}gsem%
\isanewline%
}%
\SNIP{Hybrids-Paper-Statements:thm:gi-consistent-gsem+1-1}{%
\isa{{\isasymnot}\ \isaconst{prf{\isacharunderscore}{\kern0pt}derives{\isachardot}{\kern0pt}entails}\ \isaconst{gi{\isachardot}{\kern0pt}derives}\ {\isasymemptyset}\ {\isacharparenleft}{\kern0pt}\isactrlbold {\isadigit{0}}\ \isactrlbold {\isacharequal}{\kern0pt}\ \isactrlbold {\isadigit{1}}{\isacharparenright}{\kern0pt}}%
}%
\SNIP{Hybrids-Paper-Statements:thm:gi-disj-prop+1-0}{%
\isakeywordONE{thm}\isamarkupfalse%
\ gi{\isacharunderscore}{\kern0pt}disj{\isacharunderscore}{\kern0pt}prop%
\isanewline%
}%
\SNIP{Hybrids-Paper-Statements:thm:gi-disj-prop+1-1}{%
\isa{\isaconst{prf{\isacharunderscore}{\kern0pt}derives{\isachardot}{\kern0pt}entails}\ \isaconst{gi{\isachardot}{\kern0pt}derives}\ {\isasymemptyset}\ {\isacharparenleft}{\kern0pt}\isavar{a}\ \isactrlbold {\isasymor}\ \isavar{b}{\isacharparenright}{\kern0pt}\ {\isasymLongrightarrow}\ \isaconst{prf{\isacharunderscore}{\kern0pt}derives{\isachardot}{\kern0pt}entails}\ \isaconst{gi{\isachardot}{\kern0pt}derives}\ {\isasymemptyset}\ \isavar{a}\ {\isasymor}\ \isaconst{prf{\isacharunderscore}{\kern0pt}derives{\isachardot}{\kern0pt}entails}\ \isaconst{gi{\isachardot}{\kern0pt}derives}\ {\isasymemptyset}\ \isavar{b}}%
}%
\SNIP{Hybrids-Paper-Statements:thm:gi-gsem-sound+1-0}{%
\isakeywordONE{thm}\isamarkupfalse%
\ gi{\isacharunderscore}{\kern0pt}gsem{\isacharunderscore}{\kern0pt}sound%
\isanewline%
}%
\SNIP{Hybrids-Paper-Statements:thm:gi-gsem-sound+1-1}{%
\isa{\isaconst{gsem{\isacharunderscore}{\kern0pt}sound}\ \isaconst{gi{\isachardot}{\kern0pt}derives}\ \isaconst{gfixStep}}%
}%
\SNIP{Hybrids-Paper-Statements:thm:gi-not-all-witness+1-0}{%
\isakeywordONE{thm}\isamarkupfalse%
\ gi{\isacharunderscore}{\kern0pt}not{\isacharunderscore}{\kern0pt}all{\isacharunderscore}{\kern0pt}witness%
\isanewline%
}%
\SNIP{Hybrids-Paper-Statements:thm:gi-not-all-witness+1-1}{%
\isa{\isaconst{prf{\isacharunderscore}{\kern0pt}derives{\isachardot}{\kern0pt}entails}\ \isaconst{gi{\isachardot}{\kern0pt}derives}\ {\isasymemptyset}\ {\isacharparenleft}{\kern0pt}\isactrlbold {\isasymnot}\isactrlbold A\ \isactrlbold {\isasymcdot}\ \isavar{u}{\isacharparenright}{\kern0pt}\ {\isasymLongrightarrow}\ {\isasymexists}\isabound{n}{\isachardot}{\kern0pt}\ \isaconst{prf{\isacharunderscore}{\kern0pt}derives{\isachardot}{\kern0pt}entails}\ \isaconst{gi{\isachardot}{\kern0pt}derives}\ {\isasymemptyset}\ {\isacharparenleft}{\kern0pt}\isactrlbold {\isasymnot}\isavar{u}\ \isactrlbold {\isasymcdot}\ {\isacharparenleft}{\kern0pt}\isactrlbold n\isabound{n}{\isacharparenright}{\kern0pt}{\isacharparenright}{\kern0pt}}%
}%
\SNIP{Hybrids-Paper-Statements:thm:gi-step-split+1-0}{%
\isakeywordONE{thm}\isamarkupfalse%
\ gi{\isacharunderscore}{\kern0pt}step{\isacharunderscore}{\kern0pt}split%
\isanewline%
}%
\SNIP{Hybrids-Paper-Statements:thm:gi-step-split+1-1}{%
\isa{\isaconst{gi{\isachardot}{\kern0pt}derives}\ \isavar{P}\ \isavar{{\isasymGamma}}\ \isavar{c}\ {\isasymLongrightarrow}\ \isavar{P}\ {\isasymD}{\isasymlbrakk}\isavar{{\isasymGamma}}\ {\isasymturnstile}\ \isavar{c}{\isasymrbrakk}\ {\isasymor}\ \isaconst{gfixStep}\ \isavar{P}\ \isavar{{\isasymGamma}}\ \isavar{c}}%
}%
\SNIP{Hybrids-Paper-Statements:thm:gma-ex-app-val+1-0}{%
\isakeywordONE{thm}\isamarkupfalse%
\ gma{\isacharunderscore}{\kern0pt}ex{\isacharunderscore}{\kern0pt}app{\isacharunderscore}{\kern0pt}val%
\isanewline%
}%
\SNIP{Hybrids-Paper-Statements:thm:gma-ex-app-val+1-1}{%
\isa{{\isasymemptyset}\ {\isasymturnstile}\ \isaconst{cmVal}\ {\isacharparenleft}{\kern0pt}\isaconst{gmkC}\ {\isacharparenleft}{\kern0pt}\isaconst{gms{\isacharunderscore}{\kern0pt}erO}\ {\isacharparenleft}{\kern0pt}\isaconst{gmlApp}\ \isaconst{gma{\isacharunderscore}{\kern0pt}ex{\isacharunderscore}{\kern0pt}A{\isadigit{0}}}\ \isaconst{gma{\isacharunderscore}{\kern0pt}ex{\isacharunderscore}{\kern0pt}sc}{\isacharparenright}{\kern0pt}{\isacharparenright}{\kern0pt}\ {\isacharbrackleft}{\kern0pt}{\isacharbrackright}{\kern0pt}{\isacharparenright}{\kern0pt}\ {\isacharparenleft}{\kern0pt}\isactrlbold n{\isadigit{1}}{\isacharparenright}{\kern0pt}}%
}%
\SNIP{Hybrids-Paper-Statements:thm:gma-omv-and+1-0}{%
\isakeywordONE{thm}\isamarkupfalse%
\ gma{\isacharunderscore}{\kern0pt}omv{\isacharunderscore}{\kern0pt}and%
\isanewline%
}%
\SNIP{Hybrids-Paper-Statements:thm:gma-omv-and+1-1}{%
\isa{\isaconst{omv}\ {\isacharparenleft}{\kern0pt}\isavar{a}\ \isactrlbold {\isasymand}\ \isavar{b}{\isacharparenright}{\kern0pt}\ {\isasymlbrace}\isaconst{True}{\isasymrbrace}\ {\isasymLongrightarrow}\ \isaconst{omv}\ \isavar{a}\ {\isasymlbrace}\isaconst{True}{\isasymrbrace}\isasep\isanewline%
}%
\SNIP{Hybrids-Paper-Statements:thm:gma-omv-and+1-2}{%
\isaconst{omv}\ {\isacharparenleft}{\kern0pt}\isavar{a}\ \isactrlbold {\isasymand}\ \isavar{b}{\isacharparenright}{\kern0pt}\ {\isasymlbrace}\isaconst{True}{\isasymrbrace}\ {\isasymLongrightarrow}\ \isaconst{omv}\ \isavar{b}\ {\isasymlbrace}\isaconst{True}{\isasymrbrace}}%
}%
\SNIP{Hybrids-Paper-Statements:thm:gma-omv-dperN+1-0}{%
\isakeywordONE{thm}\isamarkupfalse%
\ gma{\isacharunderscore}{\kern0pt}omv{\isacharunderscore}{\kern0pt}dperN%
\isanewline%
}%
\SNIP{Hybrids-Paper-Statements:thm:gma-omv-dperN+1-1}{%
\isa{\isaconst{omv}\ {\isacharparenleft}{\kern0pt}\isaconst{dper}\ \isaconst{DN}\ \isavar{c}\ \isavar{d}{\isacharparenright}{\kern0pt}\ {\isasymlbrace}\isaconst{True}{\isasymrbrace}\ {\isasymLongrightarrow}\ {\isasymexists}\isabound{n}{\isachardot}{\kern0pt}\ \isaconst{omv}\ {\isacharparenleft}{\kern0pt}\isaconst{cmVal}\ \isavar{c}\ {\isacharparenleft}{\kern0pt}\isactrlbold n\isabound{n}{\isacharparenright}{\kern0pt}{\isacharparenright}{\kern0pt}\ {\isasymlbrace}\isaconst{True}{\isasymrbrace}\ {\isasymand}\ \isaconst{omv}\ {\isacharparenleft}{\kern0pt}\isaconst{cmVal}\ \isavar{d}\ {\isacharparenleft}{\kern0pt}\isactrlbold n\isabound{n}{\isacharparenright}{\kern0pt}{\isacharparenright}{\kern0pt}\ {\isasymlbrace}\isaconst{True}{\isasymrbrace}}%
}%
\SNIP{Hybrids-Paper-Statements:thm:gma-omv-exq+1-0}{%
\isakeywordONE{thm}\isamarkupfalse%
\ gma{\isacharunderscore}{\kern0pt}omv{\isacharunderscore}{\kern0pt}exq%
\isanewline%
}%
\SNIP{Hybrids-Paper-Statements:thm:gma-omv-exq+1-1}{%
\isa{\isaconst{omv}\ {\isacharparenleft}{\kern0pt}\isaconst{exq}\ \isavar{b}{\isacharparenright}{\kern0pt}\ {\isasymlbrace}\isaconst{True}{\isasymrbrace}\ {\isasymLongrightarrow}\ {\isasymexists}\isabound{n}{\isachardot}{\kern0pt}\ \isaconst{omv}\ {\isacharparenleft}{\kern0pt}\isaconst{bsub}\ {\isacharparenleft}{\kern0pt}\isactrlbold n\isabound{n}{\isacharparenright}{\kern0pt}\ \isavar{b}{\isacharparenright}{\kern0pt}\ {\isasymlbrace}\isaconst{True}{\isasymrbrace}}%
}%
\SNIP{Hybrids-Paper-Statements:thm:gma-true-cmVal+1-0}{%
\isakeywordONE{thm}\isamarkupfalse%
\ gma{\isacharunderscore}{\kern0pt}true{\isacharunderscore}{\kern0pt}cmVal%
\isanewline%
}%
\SNIP{Hybrids-Paper-Statements:thm:gma-true-cmVal+1-1}{%
\isa{{\isasymlbrakk}{\isasymemptyset}\ {\isasymturnstile}\ \isavar{c}\ \isactrlbold N{\isacharsemicolon}{\kern0pt}\ \isaconst{omv}\ {\isacharparenleft}{\kern0pt}\isaconst{cmVal}\ \isavar{c}\ {\isacharparenleft}{\kern0pt}\isactrlbold n\isavar{n}{\isacharparenright}{\kern0pt}{\isacharparenright}{\kern0pt}\ {\isasymlbrace}\isaconst{True}{\isasymrbrace}{\isasymrbrakk}\ {\isasymLongrightarrow}\ {\isasymemptyset}\ {\isasymturnstile}\ \isaconst{cmVal}\ \isavar{c}\ {\isacharparenleft}{\kern0pt}\isactrlbold n\isavar{n}{\isacharparenright}{\kern0pt}}%
}%
\SNIP{Hybrids-Paper-Statements:thm:gma-true-dperN+1-0}{%
\isakeywordONE{thm}\isamarkupfalse%
\ gma{\isacharunderscore}{\kern0pt}true{\isacharunderscore}{\kern0pt}dperN%
\isanewline%
}%
\SNIP{Hybrids-Paper-Statements:thm:gma-true-dperN+1-1}{%
\isa{{\isasymlbrakk}{\isasymemptyset}\ {\isasymturnstile}\ \isavar{c}\ \isactrlbold N{\isacharsemicolon}{\kern0pt}\ {\isasymemptyset}\ {\isasymturnstile}\ \isavar{d}\ \isactrlbold N{\isacharsemicolon}{\kern0pt}\ \isaconst{omv}\ {\isacharparenleft}{\kern0pt}\isaconst{dper}\ \isaconst{DN}\ \isavar{c}\ \isavar{d}{\isacharparenright}{\kern0pt}\ {\isasymlbrace}\isaconst{True}{\isasymrbrace}{\isasymrbrakk}\ {\isasymLongrightarrow}\ {\isasymexists}\isabound{n}{\isachardot}{\kern0pt}\ {\isasymemptyset}\ {\isasymturnstile}\ \isaconst{cmVal}\ \isavar{c}\ {\isacharparenleft}{\kern0pt}\isactrlbold n\isabound{n}{\isacharparenright}{\kern0pt}\ {\isasymand}\ {\isasymemptyset}\ {\isasymturnstile}\ \isaconst{cmVal}\ \isavar{d}\ {\isacharparenleft}{\kern0pt}\isactrlbold n\isabound{n}{\isacharparenright}{\kern0pt}}%
}%
\SNIP{Hybrids-Paper-Statements:thm:gma-true-eq+1-0}{%
\isakeywordONE{thm}\isamarkupfalse%
\ gma{\isacharunderscore}{\kern0pt}true{\isacharunderscore}{\kern0pt}eq%
\isanewline%
}%
\SNIP{Hybrids-Paper-Statements:thm:gma-true-eq+1-1}{%
\isa{{\isasymlbrakk}{\isasymemptyset}\ {\isasymturnstile}\ \isavar{L}\ \isactrlbold N{\isacharsemicolon}{\kern0pt}\ {\isasymemptyset}\ {\isasymturnstile}\ \isavar{R}\ \isactrlbold N{\isacharsemicolon}{\kern0pt}\ \isaconst{omv}\ {\isacharparenleft}{\kern0pt}\isavar{L}\ \isactrlbold {\isacharequal}{\kern0pt}\ \isavar{R}{\isacharparenright}{\kern0pt}\ {\isasymlbrace}\isaconst{True}{\isasymrbrace}{\isasymrbrakk}\ {\isasymLongrightarrow}\ {\isasymemptyset}\ {\isasymturnstile}\ \isavar{L}\ \isactrlbold {\isacharequal}{\kern0pt}\ \isavar{R}}%
}%
\SNIP{Hybrids-Paper-Statements:thm:gmkC-N+1-0}{%
\isakeywordONE{thm}\isamarkupfalse%
\ gmkC{\isacharunderscore}{\kern0pt}N%
\isanewline%
}%
\SNIP{Hybrids-Paper-Statements:thm:gmkC-N+1-1}{%
\isa{{\isasymforall}\isabound{e}{\isasymin}\isaconst{set}\ \isavar{{\isasymrho}}{\isachardot}{\kern0pt}\ \isavar{{\isasymGamma}}\ {\isasymturnstile}\ \isabound{e}\ \isactrlbold N\ {\isasymLongrightarrow}\ \isavar{{\isasymGamma}}\ {\isasymturnstile}\ \isaconst{gmkC}\ \isavar{t}\ \isavar{{\isasymrho}}\ \isactrlbold N}%
}%
\SNIP{Hybrids-Paper-Statements:thm:gmkC-Suc+1-0}{%
\isakeywordONE{thm}\isamarkupfalse%
\ gmkC{\isacharunderscore}{\kern0pt}Suc%
\isanewline%
}%
\SNIP{Hybrids-Paper-Statements:thm:gmkC-Suc+1-1}{%
\isa{\isaconst{gmkC}\ {\isacharparenleft}{\kern0pt}\isaconst{gms{\isacharunderscore}{\kern0pt}liftO}\ \isavar{t}{\isacharparenright}{\kern0pt}\ {\isacharparenleft}{\kern0pt}\isavar{x}\ {\isacharhash}{\kern0pt}\ \isavar{{\isasymrho}}{\isacharparenright}{\kern0pt}\ {\isacharequal}{\kern0pt}\ \isaconst{gmkC}\ \isavar{t}\ \isavar{{\isasymrho}}}%
}%
\SNIP{Hybrids-Paper-Statements:thm:gmkC-app+1-0}{%
\isakeywordONE{thm}\isamarkupfalse%
\ gmkC{\isacharunderscore}{\kern0pt}app%
\isanewline%
}%
\SNIP{Hybrids-Paper-Statements:thm:gmkC-app+1-1}{%
\isa{\isaconst{gmkC}\ {\isacharparenleft}{\kern0pt}\isaconst{gmsApp}\ \isavar{f}\ \isavar{a}{\isacharparenright}{\kern0pt}\ \isavar{{\isasymrho}}\ {\isacharequal}{\kern0pt}\ \isaconst{cmApp}\ {\isacharparenleft}{\kern0pt}\isaconst{gmkC}\ \isavar{f}\ \isavar{{\isasymrho}}{\isacharparenright}{\kern0pt}\ {\isacharparenleft}{\kern0pt}\isaconst{gmkC}\ \isavar{a}\ \isavar{{\isasymrho}}{\isacharparenright}{\kern0pt}}%
}%
\SNIP{Hybrids-Paper-Statements:thm:gmkC-suc+1-0}{%
\isakeywordONE{thm}\isamarkupfalse%
\ gmkC{\isacharunderscore}{\kern0pt}suc%
\isanewline%
}%
\SNIP{Hybrids-Paper-Statements:thm:gmkC-suc+1-1}{%
\isa{\isaconst{gmkC}\ {\isacharparenleft}{\kern0pt}\isaconst{gmsSuc}\ \isavar{a}{\isacharparenright}{\kern0pt}\ \isavar{{\isasymrho}}\ {\isacharequal}{\kern0pt}\ \isaconst{cmApp}\ \isaconst{cmSuc}\ {\isacharparenleft}{\kern0pt}\isaconst{gmkC}\ \isavar{a}\ \isavar{{\isasymrho}}{\isacharparenright}{\kern0pt}}%
}%
\SNIP{Hybrids-Paper-Statements:thm:gmkC-var+1-0}{%
\isakeywordONE{thm}\isamarkupfalse%
\ gmkC{\isacharunderscore}{\kern0pt}var%
\isanewline%
}%
\SNIP{Hybrids-Paper-Statements:thm:gmkC-var+1-1}{%
\isa{\isaconst{gmkC}\ {\isacharparenleft}{\kern0pt}\isaconst{gmsV}\ \isavar{i}{\isacharparenright}{\kern0pt}\ \isavar{{\isasymrho}}\ {\isacharequal}{\kern0pt}\ \isaconst{cmLk}\ \isavar{{\isasymrho}}\ \isavar{i}}%
}%
\SNIP{Hybrids-Paper-Statements:thm:gmkC-zero+1-0}{%
\isakeywordONE{thm}\isamarkupfalse%
\ gmkC{\isacharunderscore}{\kern0pt}zero%
\isanewline%
}%
\SNIP{Hybrids-Paper-Statements:thm:gmkC-zero+1-1}{%
\isa{\isaconst{gmkC}\ \isaconst{gmsZero}\ \isavar{{\isasymrho}}\ {\isacharequal}{\kern0pt}\ \isaconst{cmNum}\ \isactrlbold {\isadigit{0}}}%
}%
\SNIP{Hybrids-Paper-Statements:thm:gmk-Rel-closed+1-0}{%
\isakeywordONE{thm}\isamarkupfalse%
\ gmk{\isacharunderscore}{\kern0pt}Rel{\isacharunderscore}{\kern0pt}closed%
\isanewline%
}%
\SNIP{Hybrids-Paper-Statements:thm:gmk-Rel-closed+1-1}{%
\isa{\isaconst{gmkR{\isachardot}{\kern0pt}gmk{\isacharunderscore}{\kern0pt}Rel}\ \isavar{{\isasymTheta}}\ {\isacharbrackleft}{\kern0pt}{\isacharbrackright}{\kern0pt}\ \isaconst{gmsV}\ {\isacharbrackleft}{\kern0pt}{\isacharbrackright}{\kern0pt}\ \isaconst{gmsV}\ {\isacharbrackleft}{\kern0pt}{\isacharbrackright}{\kern0pt}}%
}%
\SNIP{Hybrids-Paper-Statements:thm:gmk-bot+1-0}{%
\isakeywordONE{thm}\isamarkupfalse%
\ gmk{\isacharunderscore}{\kern0pt}bot%
\isanewline%
}%
\SNIP{Hybrids-Paper-Statements:thm:gmk-bot+1-1}{%
\isa{{\isasymemptyset}\ {\isasymturnstile}\ \isactrlbold S\ \isactrlbold {\isadigit{0}}\ \isactrlbold {\isacharequal}{\kern0pt}\ \isactrlbold {\isadigit{0}}\ {\isasymLongrightarrow}\ \isaconst{False}}%
}%
\SNIP{Hybrids-Paper-Statements:thm:gmk-closed-ElEq+1-0}{%
\isakeywordONE{thm}\isamarkupfalse%
\ gmk{\isacharunderscore}{\kern0pt}closed{\isacharunderscore}{\kern0pt}ElEq%
\isanewline%
}%
\SNIP{Hybrids-Paper-Statements:thm:gmk-closed-ElEq+1-1}{%
\isa{\isaconst{gml{\isacharunderscore}{\kern0pt}derP}\ {\isacharparenleft}{\kern0pt}\isaconst{JElEq}\ {\isacharbrackleft}{\kern0pt}{\isacharbrackright}{\kern0pt}\ \isavar{a}\ \isavar{b}\ \isavar{A}{\isacharparenright}{\kern0pt}\ {\isasymLongrightarrow}\ {\isasymemptyset}\ {\isasymturnstile}\ \isaconst{gmk{\isacharunderscore}{\kern0pt}per}\ {\isacharparenleft}{\kern0pt}\isaconst{gms{\isacharunderscore}{\kern0pt}erT}\ \isavar{A}{\isacharparenright}{\kern0pt}\ \isaconst{gmsV}\ {\isacharbrackleft}{\kern0pt}{\isacharbrackright}{\kern0pt}\ {\isacharparenleft}{\kern0pt}\isaconst{gmkC}\ {\isacharparenleft}{\kern0pt}\isaconst{gms{\isacharunderscore}{\kern0pt}erO}\ \isavar{a}{\isacharparenright}{\kern0pt}\ {\isacharbrackleft}{\kern0pt}{\isacharbrackright}{\kern0pt}{\isacharparenright}{\kern0pt}\ {\isacharparenleft}{\kern0pt}\isaconst{gmkC}\ {\isacharparenleft}{\kern0pt}\isaconst{gms{\isacharunderscore}{\kern0pt}erO}\ \isavar{b}{\isacharparenright}{\kern0pt}\ {\isacharbrackleft}{\kern0pt}{\isacharbrackright}{\kern0pt}{\isacharparenright}{\kern0pt}}%
}%
\SNIP{Hybrids-Paper-Statements:thm:gmk-codeval-N2+1-0}{%
\isakeywordONE{thm}\isamarkupfalse%
\ gmk{\isacharunderscore}{\kern0pt}codeval{\isacharunderscore}{\kern0pt}N{\isadigit{2}}%
\isanewline%
}%
\SNIP{Hybrids-Paper-Statements:thm:gmk-codeval-N2+1-1}{%
\isa{{\isasymemptyset}\ {\isasymturnstile}\ \isaconst{dper}\ \isaconst{DN}\ \isavar{c}\ \isavar{d}\ {\isasymLongrightarrow}\ {\isasymexists}\isabound{n}{\isachardot}{\kern0pt}\ {\isasymemptyset}\ {\isasymturnstile}\ \isaconst{cmVal}\ \isavar{c}\ {\isacharparenleft}{\kern0pt}\isactrlbold n\isabound{n}{\isacharparenright}{\kern0pt}\ {\isasymand}\ {\isasymemptyset}\ {\isasymturnstile}\ \isaconst{cmVal}\ \isavar{d}\ {\isacharparenleft}{\kern0pt}\isactrlbold n\isabound{n}{\isacharparenright}{\kern0pt}}%
}%
\SNIP{Hybrids-Paper-Statements:thm:gmk-codeval-N-eq+1-0}{%
\isakeywordONE{thm}\isamarkupfalse%
\ gmk{\isacharunderscore}{\kern0pt}codeval{\isacharunderscore}{\kern0pt}N{\isacharunderscore}{\kern0pt}eq%
\isanewline%
}%
\SNIP{Hybrids-Paper-Statements:thm:gmk-codeval-N-eq+1-1}{%
\isa{\isaconst{gml{\isacharunderscore}{\kern0pt}derP}\ {\isacharparenleft}{\kern0pt}\isaconst{JElEq}\ {\isacharbrackleft}{\kern0pt}{\isacharbrackright}{\kern0pt}\ \isavar{a}\ \isavar{b}\ \isaconst{gmlNat}{\isacharparenright}{\kern0pt}\ {\isasymLongrightarrow}\ {\isasymexists}\isabound{n}{\isachardot}{\kern0pt}\ {\isasymemptyset}\ {\isasymturnstile}\ \isaconst{cmVal}\ {\isacharparenleft}{\kern0pt}\isaconst{gmkC}\ {\isacharparenleft}{\kern0pt}\isaconst{gms{\isacharunderscore}{\kern0pt}erO}\ \isavar{a}{\isacharparenright}{\kern0pt}\ {\isacharbrackleft}{\kern0pt}{\isacharbrackright}{\kern0pt}{\isacharparenright}{\kern0pt}\ {\isacharparenleft}{\kern0pt}\isactrlbold n\isabound{n}{\isacharparenright}{\kern0pt}\ {\isasymand}\ {\isasymemptyset}\ {\isasymturnstile}\ \isaconst{cmVal}\ {\isacharparenleft}{\kern0pt}\isaconst{gmkC}\ {\isacharparenleft}{\kern0pt}\isaconst{gms{\isacharunderscore}{\kern0pt}erO}\ \isavar{b}{\isacharparenright}{\kern0pt}\ {\isacharbrackleft}{\kern0pt}{\isacharbrackright}{\kern0pt}{\isacharparenright}{\kern0pt}\ {\isacharparenleft}{\kern0pt}\isactrlbold n\isabound{n}{\isacharparenright}{\kern0pt}}%
}%
\SNIP{Hybrids-Paper-Statements:thm:gpg-ctl-T-val+1-0}{%
\isakeywordONE{thm}\isamarkupfalse%
\ gpg{\isacharunderscore}{\kern0pt}ctl{\isacharunderscore}{\kern0pt}T{\isacharunderscore}{\kern0pt}val%
\isanewline%
}%
\SNIP{Hybrids-Paper-Statements:thm:gpg-ctl-T-val+1-1}{%
\isa{{\isasymemptyset}\ {\isasymturnstile}\ \isaconst{cmVal}\ {\isacharparenleft}{\kern0pt}\isaconst{gmkC}\ {\isacharparenleft}{\kern0pt}\isaconst{gms{\isacharunderscore}{\kern0pt}erO}\ \isaconst{gpg{\isacharunderscore}{\kern0pt}ctl{\isacharunderscore}{\kern0pt}T}{\isacharparenright}{\kern0pt}\ {\isacharbrackleft}{\kern0pt}{\isacharbrackright}{\kern0pt}{\isacharparenright}{\kern0pt}\ {\isacharparenleft}{\kern0pt}\isactrlbold S\ {\isacharparenleft}{\kern0pt}\isactrlbold S\ \isactrlbold {\isadigit{0}}{\isacharparenright}{\kern0pt}{\isacharparenright}{\kern0pt}}%
}%
\SNIP{Hybrids-Paper-Statements:thm:gpg-ctl-no-el-nonpos-cod+1-0}{%
\isakeywordONE{thm}\isamarkupfalse%
\ gpg{\isacharunderscore}{\kern0pt}ctl{\isacharunderscore}{\kern0pt}no{\isacharunderscore}{\kern0pt}el{\isacharunderscore}{\kern0pt}nonpos{\isacharunderscore}{\kern0pt}cod%
\isanewline%
}%
\SNIP{Hybrids-Paper-Statements:thm:gpg-ctl-no-el-nonpos-cod+1-1}{%
\isa{{\isasymnot}\ \isaconst{gml{\isacharunderscore}{\kern0pt}derP}\ {\isacharparenleft}{\kern0pt}\isaconst{JTy}\ {\isacharbrackleft}{\kern0pt}{\isacharbrackright}{\kern0pt}\ {\isacharparenleft}{\kern0pt}\isaconst{gmlSig}\ \isaconst{gmlNat}\ \isaconst{gpg{\isacharunderscore}{\kern0pt}ctl{\isacharunderscore}{\kern0pt}PiF}{\isacharparenright}{\kern0pt}{\isacharparenright}{\kern0pt}}%
}%
\SNIP{Hybrids-Paper-Statements:thm:gpg-ctl-vctx-functional-not+1-0}{%
\isakeywordONE{thm}\isamarkupfalse%
\ gpg{\isacharunderscore}{\kern0pt}ctl{\isacharunderscore}{\kern0pt}vctx{\isacharunderscore}{\kern0pt}functional{\isacharunderscore}{\kern0pt}not%
\isanewline%
}%
\SNIP{Hybrids-Paper-Statements:thm:gpg-ctl-vctx-functional-not+1-1}{%
\isa{{\isasymnot}\ \isaconst{gmk{\isacharunderscore}{\kern0pt}vctx}\ {\isacharbrackleft}{\kern0pt}\isaconst{gpg{\isacharunderscore}{\kern0pt}ctl{\isacharunderscore}{\kern0pt}PiF}{\isacharbrackright}{\kern0pt}}%
}%
\SNIP{Hybrids-Paper-Statements:thm:gpg-fin-neq-rga+1-0}{%
\isakeywordONE{thm}\isamarkupfalse%
\ gpg{\isacharunderscore}{\kern0pt}fin{\isacharunderscore}{\kern0pt}neq{\isacharunderscore}{\kern0pt}rga%
\isanewline%
}%
\SNIP{Hybrids-Paper-Statements:thm:gpg-fin-neq-rga+1-1}{%
\isa{{\isasymnot}\ \isaconst{gml{\isacharunderscore}{\kern0pt}der{\isacharunderscore}{\kern0pt}fin}\ {\isacharparenleft}{\kern0pt}\isaconst{JElEq}\ {\isacharbrackleft}{\kern0pt}{\isacharbrackright}{\kern0pt}\ {\isacharparenleft}{\kern0pt}\isaconst{gmlFinEl}\ {\isadigit{2}}\ {\isadigit{0}}{\isacharparenright}{\kern0pt}\ {\isacharparenleft}{\kern0pt}\isaconst{gmlFinEl}\ {\isadigit{2}}\ {\isadigit{1}}{\isacharparenright}{\kern0pt}\ {\isacharparenleft}{\kern0pt}\isaconst{gmlFin}\ {\isadigit{2}}{\isacharparenright}{\kern0pt}{\isacharparenright}{\kern0pt}}%
}%
\SNIP{Hybrids-Paper-Statements:thm:gpg-hf-rel-consistent-rga+1-0}{%
\isakeywordONE{thm}\isamarkupfalse%
\ gpg{\isacharunderscore}{\kern0pt}hf{\isacharunderscore}{\kern0pt}rel{\isacharunderscore}{\kern0pt}consistent{\isacharunderscore}{\kern0pt}rga%
\isanewline%
}%
\SNIP{Hybrids-Paper-Statements:thm:gpg-hf-rel-consistent-rga+1-1}{%
\isa{{\isasymlbrakk}\isaconst{gzf{\isacharunderscore}{\kern0pt}le}\ \isavar{gp}\ {\isacharbraceleft}{\kern0pt}\isaconst{PNind}{\isacharcomma}{\kern0pt}\ \isaconst{PFound}{\isacharbraceright}{\kern0pt}{\isacharsemicolon}{\kern0pt}\ \isaconst{gzf{\isacharunderscore}{\kern0pt}ent}\ \isavar{gp}\ {\isacharbraceleft}{\kern0pt}{\isacharbar}{\kern0pt}{\isacharbar}{\kern0pt}{\isacharbraceright}{\kern0pt}\ {\isacharparenleft}{\kern0pt}\isactrlbold {\isadigit{0}}\ \isactrlbold {\isacharequal}{\kern0pt}\ \isactrlbold {\isadigit{1}}{\isacharparenright}{\kern0pt}{\isasymrbrakk}\ {\isasymLongrightarrow}\ {\isasymemptyset}\ {\isasymturnstile}\ \isactrlbold {\isadigit{0}}\ \isactrlbold {\isacharequal}{\kern0pt}\ \isactrlbold {\isadigit{1}}}%
}%
\SNIP{Hybrids-Paper-Statements:thm:gpg-num-eq-rga+1-0}{%
\isakeywordONE{thm}\isamarkupfalse%
\ gpg{\isacharunderscore}{\kern0pt}num{\isacharunderscore}{\kern0pt}eq{\isacharunderscore}{\kern0pt}rga%
\isanewline%
}%
\SNIP{Hybrids-Paper-Statements:thm:gpg-num-eq-rga+1-1}{%
\isa{{\isasymemptyset}\ {\isasymturnstile}\ \isactrlbold n\isavar{a}\ \isactrlbold {\isacharequal}{\kern0pt}\ \isactrlbold n\isavar{b}\ {\isasymLongrightarrow}\ \isavar{a}\ {\isacharequal}{\kern0pt}\ \isavar{b}}%
}%
\SNIP{Hybrids-Paper-Statements:thm:gpg-rimp-not-rga+1-0}{%
\isakeywordONE{thm}\isamarkupfalse%
\ gpg{\isacharunderscore}{\kern0pt}rimp{\isacharunderscore}{\kern0pt}not{\isacharunderscore}{\kern0pt}rga%
\isanewline%
}%
\SNIP{Hybrids-Paper-Statements:thm:gpg-rimp-not-rga+1-1}{%
\isa{{\isasymnot}\ \isaconst{gpg{\isacharunderscore}{\kern0pt}rimp}\ {\isacharparenleft}{\kern0pt}{\isasymturnstile}{\isacharparenright}{\kern0pt}\ \isavar{imp{\isadigit{2}}{\isachardot}{\kern0pt}{\isadigit{0}}}}%
}%
\SNIP{Hybrids-Paper-Statements:thm:gpg-val-unique-rga+1-0}{%
\isakeywordONE{thm}\isamarkupfalse%
\ gpg{\isacharunderscore}{\kern0pt}val{\isacharunderscore}{\kern0pt}unique{\isacharunderscore}{\kern0pt}rga%
\isanewline%
}%
\SNIP{Hybrids-Paper-Statements:thm:gpg-val-unique-rga+1-1}{%
\isa{{\isasymlbrakk}{\isasymemptyset}\ {\isasymturnstile}\ \isavar{c}\ \isactrlbold N{\isacharsemicolon}{\kern0pt}\ {\isasymemptyset}\ {\isasymturnstile}\ \isaconst{cmVal}\ \isavar{c}\ {\isacharparenleft}{\kern0pt}\isactrlbold n\isavar{a}{\isacharparenright}{\kern0pt}{\isacharsemicolon}{\kern0pt}\ {\isasymemptyset}\ {\isasymturnstile}\ \isaconst{cmVal}\ \isavar{c}\ {\isacharparenleft}{\kern0pt}\isactrlbold n\isavar{b}{\isacharparenright}{\kern0pt}{\isasymrbrakk}\ {\isasymLongrightarrow}\ \isavar{a}\ {\isacharequal}{\kern0pt}\ \isavar{b}}%
}%
\SNIP{Hybrids-Paper-Statements:thm:grk-rim-host+1-0}{%
\isakeywordONE{thm}\isamarkupfalse%
\ grk{\isacharunderscore}{\kern0pt}rim{\isacharunderscore}{\kern0pt}host%
\isanewline%
}%
\SNIP{Hybrids-Paper-Statements:thm:grk-rim-host+1-1}{%
\isa{\isaconst{rim{\isacharunderscore}{\kern0pt}host}\ {\isacharparenleft}{\kern0pt}\isaconst{wftx}\ \isaconst{grk{\isacharunderscore}{\kern0pt}E}{\isacharparenright}{\kern0pt}\ {\isacharparenleft}{\kern0pt}\isaconst{hstepx}\ \isaconst{grk{\isacharunderscore}{\kern0pt}E}{\isacharparenright}{\kern0pt}\ \isaconst{grk{\isacharunderscore}{\kern0pt}ent}\ {\isacharparenleft}{\kern0pt}{\isasymlambda}{\isacharunderscore}{\kern0pt}{\isachardot}{\kern0pt}\ \isaconst{True}{\isacharparenright}{\kern0pt}\ \isaconst{grk{\isacharunderscore}{\kern0pt}imp}}%
}%
\SNIP{Hybrids-Paper-Statements:thm:gtg-hf-true+1-0}{%
\isakeywordONE{thm}\isamarkupfalse%
\ gtg{\isacharunderscore}{\kern0pt}hf{\isacharunderscore}{\kern0pt}true%
\isanewline%
}%
\SNIP{Hybrids-Paper-Statements:thm:gtg-hf-true+1-1}{%
\isa{{\isasymlbrakk}\isaconst{PInf}\ {\isasymnotin}\ \isavar{gp}{\isacharsemicolon}{\kern0pt}\ \isaconst{gzf{\isacharunderscore}{\kern0pt}ent}\ \isavar{gp}\ {\isacharbraceleft}{\kern0pt}{\isacharbar}{\kern0pt}{\isacharbar}{\kern0pt}{\isacharbraceright}{\kern0pt}\ \isavar{c}{\isasymrbrakk}\ {\isasymLongrightarrow}\ \isaconst{gzf{\isacharunderscore}{\kern0pt}eval{\isachardot}{\kern0pt}gzv}\ \isaconst{hmem}\ \isaconst{hemp}\ \isaconst{hpair}\ \isaconst{huni}\ \isaconst{hpow}\ \isaconst{hrep}\ \isaconst{hsep}\ {\isadigit{0}}\ \isaconst{hch}\ \isavar{{\isasymrho}}\ \isavar{c}\ {\isacharparenleft}{\kern0pt}\isaconst{VN}\ {\isasymlbrace}\isaconst{True}{\isasymrbrace}{\isacharparenright}{\kern0pt}}%
}%
\SNIP{Hybrids-Paper-Statements:thm:gtg-uZ-uZF+1-0}{%
\isakeywordONE{thm}\isamarkupfalse%
\ gtg{\isacharunderscore}{\kern0pt}uZ{\isacharunderscore}{\kern0pt}uZF%
\isanewline%
}%
\SNIP{Hybrids-Paper-Statements:thm:gtg-uZ-uZF+1-1}{%
\isa{\isaconst{gzf{\isacharunderscore}{\kern0pt}frm{\isachardot}{\kern0pt}gml{\isacharunderscore}{\kern0pt}psat}\ \isaconst{hmem}\ \isavar{{\isasymeta}}\ \isaconst{gml{\isacharunderscore}{\kern0pt}uZ}\ \isaconst{True}\ {\isasymLongrightarrow}\ \isaconst{gzf{\isacharunderscore}{\kern0pt}frm{\isachardot}{\kern0pt}gml{\isacharunderscore}{\kern0pt}psat}\ \isaconst{hmem}\ \isavar{{\isasymeta}}\ \isaconst{gml{\isacharunderscore}{\kern0pt}uZF}\ \isaconst{True}}%
}%
\SNIP{Hybrids-Paper-Statements:thm:gtgc-accept-of-mem+1-0}{%
\isakeywordONE{thm}\isamarkupfalse%
\ gtgc{\isacharunderscore}{\kern0pt}accept{\isacharunderscore}{\kern0pt}of{\isacharunderscore}{\kern0pt}mem%
\isanewline%
}%
\SNIP{Hybrids-Paper-Statements:thm:gtgc-accept-of-mem+1-1}{%
\isa{{\isasymlbrakk}\isaconst{prf{\isacharunderscore}{\kern0pt}derives{\isachardot}{\kern0pt}valid}\ {\isacharparenleft}{\kern0pt}\isaconst{cz{\isacharunderscore}{\kern0pt}DR}\ {\isacharparenleft}{\kern0pt}\isaconst{gtgc{\isacharunderscore}{\kern0pt}rel}\ \isavar{Ps}{\isacharparenright}{\kern0pt}{\isacharparenright}{\kern0pt}\ \isavar{Q}{\isacharsemicolon}{\kern0pt}\ \isavar{Q}\ {\isasymC}{\isasymlbrakk}{\isacharbraceleft}{\kern0pt}{\isacharbar}{\kern0pt}{\isacharbar}{\kern0pt}{\isacharbraceright}{\kern0pt}\ {\isasymturnstile}\ \isavar{c}{\isasymrbrakk}{\isacharsemicolon}{\kern0pt}\ \isaconst{cz{\isacharunderscore}{\kern0pt}ngd}\ {\isacharbraceleft}{\kern0pt}{\isacharbar}{\kern0pt}{\isacharbar}{\kern0pt}{\isacharbraceright}{\kern0pt}\ \isavar{c}{\isasymrbrakk}\ {\isasymLongrightarrow}\ {\isasymexists}\isabound{L}{\isachardot}{\kern0pt}\ {\isasymemptyset}\ {\isasymturnstile}\ \isaconst{iChkD}\ {\isacharparenleft}{\kern0pt}\isaconst{drvChkIdxG}\ {\isacharparenleft}{\kern0pt}\isaconst{gtgc{\isacharunderscore}{\kern0pt}tbl}\ \isavar{Ps}{\isacharparenright}{\kern0pt}{\isacharparenright}{\kern0pt}\ {\isacharparenleft}{\kern0pt}\isactrlbold n\isabound{L}{\isacharparenright}{\kern0pt}\ {\isacharparenleft}{\kern0pt}\isactrlbold n{\isasymlbrace}\isavar{c}{\isasymrbrace}{\isacharparenright}{\kern0pt}}%
}%
\SNIP{Hybrids-Paper-Statements:thm:gtgc-crows+1-0}{%
\isakeywordONE{thm}\isamarkupfalse%
\ gtgc{\isacharunderscore}{\kern0pt}crows%
\isanewline%
}%
\SNIP{Hybrids-Paper-Statements:thm:gtgc-crows+1-1}{%
\isa{\isaconst{crows}\ {\isacharparenleft}{\kern0pt}\isaconst{gtgc{\isacharunderscore}{\kern0pt}tbl}\ \isavar{Ps}{\isacharparenright}{\kern0pt}\ {\isacharparenleft}{\kern0pt}\isaconst{gtgc{\isacharunderscore}{\kern0pt}rel}\ \isavar{Ps}{\isacharparenright}{\kern0pt}}%
}%
\SNIP{Hybrids-Paper-Statements:thm:gtgc-tbl-Nil+1-0}{%
\isakeywordONE{thm}\isamarkupfalse%
\ gtgc{\isacharunderscore}{\kern0pt}tbl{\isacharunderscore}{\kern0pt}Nil%
\isanewline%
}%
\SNIP{Hybrids-Paper-Statements:thm:gtgc-tbl-Nil+1-1}{%
\isa{\isaconst{gtgc{\isacharunderscore}{\kern0pt}tbl}\ {\isacharbrackleft}{\kern0pt}{\isacharbrackright}{\kern0pt}\ {\isacharequal}{\kern0pt}\ \isaconst{cz{\isacharunderscore}{\kern0pt}tblZFCS}}%
}%
\SNIP{Hybrids-Paper-Statements:thm:gxh-tc-transfer+1-0}{%
\isakeywordONE{thm}\isamarkupfalse%
\ gxh{\isacharunderscore}{\kern0pt}tc{\isacharunderscore}{\kern0pt}transfer%
\isanewline%
}%
\SNIP{Hybrids-Paper-Statements:thm:gxh-tc-transfer+1-1}{%
\isa{{\isasymlbrakk}\isaconst{PSati}\ {\isasymin}\ \isavar{gp}{\isacharsemicolon}{\kern0pt}\ \isaconst{PInf}\ {\isasymin}\ \isavar{gp}{\isacharsemicolon}{\kern0pt}\ \isaconst{PFound}\ {\isasymin}\ \isavar{gp}{\isacharsemicolon}{\kern0pt}\ \isaconst{gxh{\isacharunderscore}{\kern0pt}incons}\ {\isacharparenleft}{\kern0pt}{\isasymlambda}\isabound{c}{\isachardot}{\kern0pt}\ \isaconst{zf{\isacharunderscore}{\kern0pt}syntax{\isachardot}{\kern0pt}zf{\isacharunderscore}{\kern0pt}axiom}\ {\isasymlbrace}\isaconst{roNot}{\isasymrbrace}\ {\isasymlbrace}\isaconst{roOr}{\isasymrbrace}\ {\isasymlbrace}\isaconst{roEq}{\isasymrbrace}\ {\isadigit{1}}{\isadigit{0}}\ {\isadigit{1}}{\isadigit{1}}\ \isavar{wac}\ \isabound{c}\ {\isasymor}\ \isaconst{tcAx}\ \isabound{c}{\isacharparenright}{\kern0pt}\ {\isacharbraceleft}{\kern0pt}{\isadigit{2}}{\isadigit{4}}{\isacharbraceright}{\kern0pt}\ {\isacharparenleft}{\kern0pt}{\isasymlambda}{\isacharunderscore}{\kern0pt}{\isachardot}{\kern0pt}\ {\isadigit{2}}{\isacharparenright}{\kern0pt}{\isasymrbrakk}\ {\isasymLongrightarrow}\ {\isasymexists}\isabound{Q}{\isachardot}{\kern0pt}\ \isaconst{prf{\isacharunderscore}{\kern0pt}derives{\isachardot}{\kern0pt}proves}\ {\isacharparenleft}{\kern0pt}\isaconst{gzf{\isacharunderscore}{\kern0pt}derives}\ \isavar{gp}{\isacharparenright}{\kern0pt}\ \isabound{Q}\ {\isacharbraceleft}{\kern0pt}{\isacharbar}{\kern0pt}{\isacharbar}{\kern0pt}{\isacharbraceright}{\kern0pt}\ {\isacharparenleft}{\kern0pt}\isactrlbold {\isadigit{0}}\ \isactrlbold {\isacharequal}{\kern0pt}\ \isactrlbold {\isadigit{1}}{\isacharparenright}{\kern0pt}}%
}%
\SNIP{Hybrids-Paper-Statements:thm:gxh-tu-transfer+1-0}{%
\isakeywordONE{thm}\isamarkupfalse%
\ gxh{\isacharunderscore}{\kern0pt}tu{\isacharunderscore}{\kern0pt}transfer%
\isanewline%
}%
\SNIP{Hybrids-Paper-Statements:thm:gxh-tu-transfer+1-1}{%
\isa{{\isasymlbrakk}\isaconst{PSati}\ {\isasymin}\ \isavar{gp}{\isacharsemicolon}{\kern0pt}\ \isaconst{PInf}\ {\isasymin}\ \isavar{gp}{\isacharsemicolon}{\kern0pt}\ \isaconst{PFound}\ {\isasymin}\ \isavar{gp}{\isacharsemicolon}{\kern0pt}\ \isaconst{gxh{\isacharunderscore}{\kern0pt}incons}\ {\isacharparenleft}{\kern0pt}{\isasymlambda}\isabound{c}{\isachardot}{\kern0pt}\ \isaconst{zf{\isacharunderscore}{\kern0pt}syntax{\isachardot}{\kern0pt}zf{\isacharunderscore}{\kern0pt}axiom}\ {\isasymlbrace}\isaconst{roNot}{\isasymrbrace}\ {\isasymlbrace}\isaconst{roOr}{\isasymrbrace}\ {\isasymlbrace}\isaconst{roEq}{\isasymrbrace}\ {\isadigit{1}}{\isadigit{0}}\ {\isadigit{1}}{\isadigit{1}}\ \isavar{wac}\ \isabound{c}\ {\isasymor}\ \isaconst{tuAx}\ \isabound{c}{\isacharparenright}{\kern0pt}\ {\isacharbraceleft}{\kern0pt}{\isadigit{2}}{\isadigit{5}}{\isacharbraceright}{\kern0pt}\ {\isacharparenleft}{\kern0pt}{\isasymlambda}{\isacharunderscore}{\kern0pt}{\isachardot}{\kern0pt}\ {\isadigit{1}}{\isacharparenright}{\kern0pt}{\isasymrbrakk}\ {\isasymLongrightarrow}\ {\isasymexists}\isabound{Q}{\isachardot}{\kern0pt}\ \isaconst{prf{\isacharunderscore}{\kern0pt}derives{\isachardot}{\kern0pt}proves}\ {\isacharparenleft}{\kern0pt}\isaconst{gzf{\isacharunderscore}{\kern0pt}derives}\ \isavar{gp}{\isacharparenright}{\kern0pt}\ \isabound{Q}\ {\isacharbraceleft}{\kern0pt}{\isacharbar}{\kern0pt}{\isacharbar}{\kern0pt}{\isacharbraceright}{\kern0pt}\ {\isacharparenleft}{\kern0pt}\isactrlbold {\isadigit{0}}\ \isactrlbold {\isacharequal}{\kern0pt}\ \isactrlbold {\isadigit{1}}{\isacharparenright}{\kern0pt}}%
}%
\SNIP{Hybrids-Paper-Statements:thm:gz-dI-rga+1-0}{%
\isakeywordONE{thm}\isamarkupfalse%
\ gz{\isacharunderscore}{\kern0pt}dI{\isacharunderscore}{\kern0pt}rga%
\isanewline%
}%
\SNIP{Hybrids-Paper-Statements:thm:gz-dI-rga+1-1}{%
\isa{\isavar{P}\ {\isasymD}{\isasymlbrakk}\isavar{{\isasymGamma}}\ {\isasymturnstile}\ \isavar{cc}{\isasymrbrakk}\ {\isasymLongrightarrow}\ \isaconst{gzf{\isacharunderscore}{\kern0pt}derives}\ \isavar{gp}\ \isavar{P}\ \isavar{{\isasymGamma}}\ \isavar{cc}}%
}%
\SNIP{Hybrids-Paper-Statements:thm:gze-ir-sub1+1-0}{%
\isakeywordONE{thm}\isamarkupfalse%
\ gze{\isacharunderscore}{\kern0pt}ir{\isacharunderscore}{\kern0pt}sub{\isadigit{1}}%
\isanewline%
}%
\SNIP{Hybrids-Paper-Statements:thm:gze-ir-sub1+1-1}{%
\isa{{\isasymlbrakk}\isaconst{prf{\isacharunderscore}{\kern0pt}derives{\isachardot}{\kern0pt}entails}\ {\isacharparenleft}{\kern0pt}\isaconst{gzf{\isacharunderscore}{\kern0pt}derives}\ \isavar{gp}{\isacharparenright}{\kern0pt}\ \isavar{{\isasymGamma}}\ \isavar{c}{\isacharsemicolon}{\kern0pt}\ \isaconst{wfcW}\ {\isacharparenleft}{\kern0pt}\isaconst{wftx}\ \isaconst{gzE}{\isacharparenright}{\kern0pt}\ \isavar{{\isasymGamma}}{\isacharsemicolon}{\kern0pt}\ \isaconst{wftx}\ \isaconst{gzE}\ \isavar{s}{\isacharsemicolon}{\kern0pt}\ \isaconst{wftx}\ \isaconst{gzE}\ \isavar{c}{\isasymrbrakk}\ {\isasymLongrightarrow}\ \isaconst{prf{\isacharunderscore}{\kern0pt}derives{\isachardot}{\kern0pt}entails}\ {\isacharparenleft}{\kern0pt}\isaconst{gzf{\isacharunderscore}{\kern0pt}derives}\ \isavar{gp}{\isacharparenright}{\kern0pt}\ {\isacharparenleft}{\kern0pt}{\isacharbrackleft}{\kern0pt}\isavar{v}{\isasymZpinj}\isavar{s}{\isacharbrackright}{\kern0pt}\isavar{{\isasymGamma}}{\isacharparenright}{\kern0pt}\ {\isacharparenleft}{\kern0pt}{\isacharbrackleft}{\kern0pt}\isavar{v}{\isasymZpinj}\isavar{s}{\isacharbrackright}{\kern0pt}\isavar{c}{\isacharparenright}{\kern0pt}}%
}%
\SNIP{Hybrids-Paper-Statements:thm:gzf-byI+1-0}{%
\isakeywordONE{thm}\isamarkupfalse%
\ gzf{\isacharunderscore}{\kern0pt}byI%
\isanewline%
}%
\SNIP{Hybrids-Paper-Statements:thm:gzf-byI+1-1}{%
\isa{{\isasymlbrakk}{\isasymAnd}\isabound{j}{\isachardot}{\kern0pt}\ \isabound{j}\ {\isasymin}\ \isaconst{set}\ \isavar{Js}\ {\isasymLongrightarrow}\ \isaconst{prf{\isacharunderscore}{\kern0pt}derives{\isachardot}{\kern0pt}entails}\ {\isacharparenleft}{\kern0pt}\isaconst{gzf{\isacharunderscore}{\kern0pt}derives}\ \isavar{gp}{\isacharparenright}{\kern0pt}\ {\isacharparenleft}{\kern0pt}\isaconst{fst}\ \isabound{j}{\isacharparenright}{\kern0pt}\ {\isacharparenleft}{\kern0pt}\isaconst{snd}\ \isabound{j}{\isacharparenright}{\kern0pt}{\isacharsemicolon}{\kern0pt}\ {\isasymAnd}\isabound{P}{\isachardot}{\kern0pt}\ \isaconst{set}\ \isavar{Js}\ {\isasymsubseteq}\ \isaconst{set}\ \isabound{P}\ {\isasymLongrightarrow}\ \isaconst{gzf{\isacharunderscore}{\kern0pt}derives}\ \isavar{gp}\ \isabound{P}\ \isavar{{\isasymGamma}}\ \isavar{c}{\isasymrbrakk}\ {\isasymLongrightarrow}\ \isaconst{prf{\isacharunderscore}{\kern0pt}derives{\isachardot}{\kern0pt}entails}\ {\isacharparenleft}{\kern0pt}\isaconst{gzf{\isacharunderscore}{\kern0pt}derives}\ \isavar{gp}{\isacharparenright}{\kern0pt}\ \isavar{{\isasymGamma}}\ \isavar{c}}%
}%
\SNIP{Hybrids-Paper-Statements:thm:gzf-ent-entails+1-0}{%
\isakeywordONE{thm}\isamarkupfalse%
\ gzf{\isacharunderscore}{\kern0pt}ent{\isacharunderscore}{\kern0pt}entails%
\isanewline%
}%
\SNIP{Hybrids-Paper-Statements:thm:gzf-ent-entails+1-1}{%
\isa{\isaconst{gzf{\isacharunderscore}{\kern0pt}ent}\ \isavar{gp}\ \isavar{{\isasymGamma}}\ \isavar{cc}\ {\isasymLongrightarrow}\ \isaconst{prf{\isacharunderscore}{\kern0pt}derives{\isachardot}{\kern0pt}entails}\ {\isacharparenleft}{\kern0pt}\isaconst{gzf{\isacharunderscore}{\kern0pt}derives}\ \isavar{gp}{\isacharparenright}{\kern0pt}\ \isavar{{\isasymGamma}}\ \isavar{cc}}%
}%
\SNIP{Hybrids-Paper-Statements:thm:gzf-fin-arith-true+1-0}{%
\isakeywordONE{thm}\isamarkupfalse%
\ gzf{\isacharunderscore}{\kern0pt}fin{\isacharunderscore}{\kern0pt}arith{\isacharunderscore}{\kern0pt}true%
\isanewline%
}%
\SNIP{Hybrids-Paper-Statements:thm:gzf-fin-arith-true+1-1}{%
\isa{{\isasymlbrakk}\isaconst{PInf}\ {\isasymnotin}\ \isavar{gp}{\isacharsemicolon}{\kern0pt}\ \isaconst{gzf{\isacharunderscore}{\kern0pt}ent}\ \isavar{gp}\ {\isacharbraceleft}{\kern0pt}{\isacharbar}{\kern0pt}{\isacharbar}{\kern0pt}{\isacharbraceright}{\kern0pt}\ \isavar{c}{\isacharsemicolon}{\kern0pt}\ \isaconst{wft}\ \isavar{c}{\isacharsemicolon}{\kern0pt}\ \isaconst{Syntax{\isacharunderscore}{\kern0pt}Term{\isachardot}{\kern0pt}closed}\ \isavar{c}{\isasymrbrakk}\ {\isasymLongrightarrow}\ \isaconst{omv}\ \isavar{c}\ {\isasymlbrace}\isaconst{True}{\isasymrbrace}}%
}%
\SNIP{Hybrids-Paper-Statements:thm:gzf-valid+1-0}{%
\isakeywordONE{thm}\isamarkupfalse%
\ gzf{\isacharunderscore}{\kern0pt}valid%
\isanewline%
}%
\SNIP{Hybrids-Paper-Statements:thm:gzf-valid+1-1}{%
\isa{{\isasymlbrakk}\isaconst{prf{\isacharunderscore}{\kern0pt}derives{\isachardot}{\kern0pt}valid}\ {\isacharparenleft}{\kern0pt}\isaconst{gzf{\isacharunderscore}{\kern0pt}derives}\ \isavar{gp}{\isacharparenright}{\kern0pt}\ \isavar{P}{\isacharsemicolon}{\kern0pt}\ \isavar{P}\ {\isasymC}{\isasymlbrakk}\isavar{G}\ {\isasymturnstile}\ \isavar{d}{\isasymrbrakk}{\isasymrbrakk}\ {\isasymLongrightarrow}\ \isaconst{gzf{\isacharunderscore}{\kern0pt}ent}\ \isavar{gp}\ \isavar{G}\ \isavar{d}}%
}%
\SNIP{Hybrids-Paper-Statements:thm:gzq-gs-sep-S+1-0}{%
\isakeywordONE{thm}\isamarkupfalse%
\ gzq{\isacharunderscore}{\kern0pt}gs{\isacharunderscore}{\kern0pt}sep{\isacharunderscore}{\kern0pt}S%
\isanewline%
}%
\SNIP{Hybrids-Paper-Statements:thm:gzq-gs-sep-S+1-1}{%
\isa{\isaconst{osnd}\ {\isacharparenleft}{\kern0pt}\isaconst{dest{\isadigit{2}}}\ {\isasymlbrace}\isaconst{roApp}{\isasymrbrace}\ {\isacharparenleft}{\kern0pt}\isaconst{ofst}\ {\isacharparenleft}{\kern0pt}\isaconst{dest{\isadigit{2}}}\ {\isasymlbrace}\isaconst{roApp}{\isasymrbrace}\ {\isacharparenleft}{\kern0pt}\isaconst{osnd}\ {\isacharparenleft}{\kern0pt}\isaconst{dest{\isadigit{2}}}\ {\isasymlbrace}\isaconst{roApp}{\isasymrbrace}\ {\isacharparenleft}{\kern0pt}\isaconst{gzS}\ {\isacharparenleft}{\kern0pt}\isaconst{gzSep}\ \isavar{a}\ \isavar{f}{\isacharparenright}{\kern0pt}{\isacharparenright}{\kern0pt}{\isacharparenright}{\kern0pt}{\isacharparenright}{\kern0pt}{\isacharparenright}{\kern0pt}{\isacharparenright}{\kern0pt}{\isacharparenright}{\kern0pt}\ {\isacharequal}{\kern0pt}\ \isavar{a}\isasep\isanewline%
}%
\SNIP{Hybrids-Paper-Statements:thm:gzq-gs-sep-S+1-2}{%
\isaconst{osnd}\ {\isacharparenleft}{\kern0pt}\isaconst{dest{\isadigit{2}}}\ {\isasymlbrace}\isaconst{roApp}{\isasymrbrace}\ {\isacharparenleft}{\kern0pt}\isaconst{osnd}\ {\isacharparenleft}{\kern0pt}\isaconst{dest{\isadigit{2}}}\ {\isasymlbrace}\isaconst{roApp}{\isasymrbrace}\ {\isacharparenleft}{\kern0pt}\isaconst{gzS}\ {\isacharparenleft}{\kern0pt}\isaconst{gzSep}\ \isavar{a}\ \isavar{f}{\isacharparenright}{\kern0pt}{\isacharparenright}{\kern0pt}{\isacharparenright}{\kern0pt}{\isacharparenright}{\kern0pt}{\isacharparenright}{\kern0pt}\ {\isacharequal}{\kern0pt}\ \isavar{f}}%
}%
\SNIP{Hybrids-Paper-Statements:thm:hc-mem-unf+1-0}{%
\isakeywordONE{thm}\isamarkupfalse%
\ hc{\isacharunderscore}{\kern0pt}mem{\isacharunderscore}{\kern0pt}unf%
\isanewline%
}%
\SNIP{Hybrids-Paper-Statements:thm:hc-mem-unf+1-1}{%
\isa{\isaconst{hcMem}\ \isavar{y}\ \isavar{x}\ {\isacharequal}{\kern0pt}\ \isactrlbold {\isasymnot}\isactrlbold A\ \isactrlbold {\isasymcdot}\ {\isacharparenleft}{\kern0pt}\isactrlbold {\isasymlambda}{\isacharparenleft}{\kern0pt}\isactrlbold {\isasymnot}\isaconst{hcD}\ {\isacharparenleft}{\kern0pt}{\isasymupharpoonleft}\isavar{x}{\isacharparenright}{\kern0pt}\ \isactrlbold v\isactrlsub {\isadigit{0}}\ \isactrlbold {\isacharequal}{\kern0pt}\ \isactrlbold S\ {\isacharparenleft}{\kern0pt}\isactrlbold S\ {\isacharparenleft}{\kern0pt}{\isasymupharpoonleft}\isavar{y}{\isacharparenright}{\kern0pt}{\isacharparenright}{\kern0pt}{\isacharparenright}{\kern0pt}{\isacharparenright}{\kern0pt}}%
}%
\SNIP{Hybrids-Paper-Statements:thm:iChkI-genuine-proves+1-0}{%
\isakeywordONE{thm}\isamarkupfalse%
\ iChkI{\isacharunderscore}{\kern0pt}genuine{\isacharunderscore}{\kern0pt}proves%
\isanewline%
}%
\SNIP{Hybrids-Paper-Statements:thm:iChkI-genuine-proves+1-1}{%
\isa{{\isasymemptyset}\ {\isasymturnstile}\ \isaconst{iChkD}\ {\isacharparenleft}{\kern0pt}\isaconst{drvChkIdxG}\ {\isacharparenleft}{\kern0pt}\isaconst{drvChkList}\ {\isacharat}{\kern0pt}\ {\isacharbrackleft}{\kern0pt}\isaconst{chkGfixIdx}{\isacharbrackright}{\kern0pt}{\isacharparenright}{\kern0pt}{\isacharparenright}{\kern0pt}\ {\isacharparenleft}{\kern0pt}\isactrlbold n\isavar{p}{\isacharparenright}{\kern0pt}\ {\isacharparenleft}{\kern0pt}\isactrlbold n{\isasymlbrace}\isavar{c}{\isasymrbrace}{\isacharparenright}{\kern0pt}\ {\isasymLongrightarrow}\ {\isasymexists}\isabound{P}{\isachardot}{\kern0pt}\ \isavar{p}\ {\isacharequal}{\kern0pt}\ {\isasymlbrace}\isabound{P}{\isasymrbrace}\ {\isasymand}\ \isaconst{prf{\isacharunderscore}{\kern0pt}derives{\isachardot}{\kern0pt}proves}\ \isaconst{gi{\isachardot}{\kern0pt}derives}\ \isabound{P}\ {\isasymemptyset}\ \isavar{c}}%
}%
\SNIP{Hybrids-Paper-Statements:thm:iChk-genuine-proves+1-0}{%
\isakeywordONE{thm}\isamarkupfalse%
\ iChk{\isacharunderscore}{\kern0pt}genuine{\isacharunderscore}{\kern0pt}proves%
\isanewline%
}%
\SNIP{Hybrids-Paper-Statements:thm:iChk-genuine-proves+1-1}{%
\isa{{\isasymemptyset}\ {\isasymturnstile}\ \isaconst{iChk}\ {\isacharparenleft}{\kern0pt}\isactrlbold n\isavar{p}{\isacharparenright}{\kern0pt}\ {\isacharparenleft}{\kern0pt}\isactrlbold n{\isasymlbrace}\isavar{c}{\isasymrbrace}{\isacharparenright}{\kern0pt}\ {\isasymLongrightarrow}\ {\isasymexists}\isabound{P}{\isachardot}{\kern0pt}\ \isavar{p}\ {\isacharequal}{\kern0pt}\ {\isasymlbrace}\isabound{P}{\isasymrbrace}\ {\isasymand}\ \isabound{P}\ {\isasymP}{\isasymlbrakk}{\isasymemptyset}\ {\isasymturnstile}\ \isavar{c}{\isasymrbrakk}}%
}%
\SNIP{Hybrids-Paper-Statements:thm:ir-cmp-num2+1-0}{%
\isakeywordONE{thm}\isamarkupfalse%
\ ir{\isacharunderscore}{\kern0pt}cmp{\isacharunderscore}{\kern0pt}num{\isadigit{2}}%
\isanewline%
}%
\SNIP{Hybrids-Paper-Statements:thm:ir-cmp-num2+1-1}{%
\isa{{\isasymlbrakk}\isavar{{\isasymGamma}}\ {\isasymturnstile}\ \isavar{a}\ \isactrlbold {\isacharequal}{\kern0pt}\ \isactrlbold n\isavar{x}{\isacharsemicolon}{\kern0pt}\ \isavar{{\isasymGamma}}\ {\isasymturnstile}\ \isavar{b}\ \isactrlbold {\isacharequal}{\kern0pt}\ \isactrlbold n\isavar{y}{\isasymrbrakk}\ {\isasymLongrightarrow}\ \isavar{{\isasymGamma}}\ {\isasymturnstile}\ \isaconst{cmp}\ \isavar{K}\ \isactrlbold {\isasymcdot}\ \isavar{a}\ \isactrlbold {\isasymcdot}\ \isavar{b}\ \isactrlbold {\isacharequal}{\kern0pt}\ \isactrlbold n\isaconst{pr{\isadigit{2}}fi}\ \isavar{K}\ \isavar{x}\ \isavar{y}}%
}%
\SNIP{Hybrids-Paper-Statements:thm:ir-disj-prop+1-0}{%
\isakeywordONE{thm}\isamarkupfalse%
\ ir{\isacharunderscore}{\kern0pt}disj{\isacharunderscore}{\kern0pt}prop%
\isanewline%
}%
\SNIP{Hybrids-Paper-Statements:thm:ir-disj-prop+1-1}{%
\isa{{\isasymemptyset}\ {\isasymturnstile}\ \isavar{a}\ \isactrlbold {\isasymor}\ \isavar{b}\ {\isasymLongrightarrow}\ {\isasymemptyset}\ {\isasymturnstile}\ \isavar{a}\ {\isasymor}\ {\isasymemptyset}\ {\isasymturnstile}\ \isavar{b}}%
}%
\SNIP{Hybrids-Paper-Statements:thm:ir-mkAppS-code+1-0}{%
\isakeywordONE{thm}\isamarkupfalse%
\ ir{\isacharunderscore}{\kern0pt}mkAppS{\isacharunderscore}{\kern0pt}code%
\isanewline%
}%
\SNIP{Hybrids-Paper-Statements:thm:ir-mkAppS-code+1-1}{%
\isa{{\isasymlbrakk}\isavar{{\isasymGamma}}\ {\isasymturnstile}\ \isavar{a}\ \isactrlbold {\isacharequal}{\kern0pt}\ \isactrlbold n{\isasymlbrace}\isavar{f}{\isasymrbrace}{\isacharsemicolon}{\kern0pt}\ \isavar{{\isasymGamma}}\ {\isasymturnstile}\ \isavar{b}\ \isactrlbold {\isacharequal}{\kern0pt}\ \isactrlbold n{\isasymlbrace}\isavar{u}{\isasymrbrace}{\isasymrbrakk}\ {\isasymLongrightarrow}\ \isavar{{\isasymGamma}}\ {\isasymturnstile}\ \isaconst{mkAppS}\ \isavar{a}\ \isavar{b}\ \isactrlbold {\isacharequal}{\kern0pt}\ \isactrlbold n{\isasymlbrace}\isavar{f}\ \isactrlbold {\isasymcdot}\ \isavar{u}{\isasymrbrace}}%
}%
\SNIP{Hybrids-Paper-Statements:thm:ir-num-ne+1-0}{%
\isakeywordONE{thm}\isamarkupfalse%
\ ir{\isacharunderscore}{\kern0pt}num{\isacharunderscore}{\kern0pt}ne%
\isanewline%
}%
\SNIP{Hybrids-Paper-Statements:thm:ir-num-ne+1-1}{%
\isa{\isavar{j}\ {\isasymnoteq}\ \isavar{k}\ {\isasymLongrightarrow}\ \isavar{{\isasymGamma}}\ {\isasymturnstile}\ \isactrlbold n\isavar{j}\ \isactrlbold {\isasymnoteq}\ \isactrlbold n\isavar{k}}%
}%
\SNIP{Hybrids-Paper-Statements:thm:ir-zero-or-sucR+1-0}{%
\isakeywordONE{thm}\isamarkupfalse%
\ ir{\isacharunderscore}{\kern0pt}zero{\isacharunderscore}{\kern0pt}or{\isacharunderscore}{\kern0pt}sucR%
\isanewline%
}%
\SNIP{Hybrids-Paper-Statements:thm:ir-zero-or-sucR+1-1}{%
\isa{\isavar{{\isasymGamma}}\ {\isasymturnstile}\ \isavar{x}\ \isactrlbold N\ {\isasymLongrightarrow}\ \isavar{{\isasymGamma}}\ {\isasymturnstile}\ \isavar{x}\ \isactrlbold {\isacharequal}{\kern0pt}\ \isactrlbold {\isadigit{0}}\ \isactrlbold {\isasymor}\ \isavar{x}\ \isactrlbold {\isacharequal}{\kern0pt}\ \isactrlbold S\ \isaconst{trmPredR}\ \isavar{x}}%
}%
\SNIP{Hybrids-Paper-Statements:thm:n2pr-dec-fset-cpx+1-0}{%
\isakeywordONE{thm}\isamarkupfalse%
\ n{\isadigit{2}}pr{\isacharunderscore}{\kern0pt}dec{\isacharunderscore}{\kern0pt}fset{\isacharunderscore}{\kern0pt}cpx%
\isanewline%
}%
\SNIP{Hybrids-Paper-Statements:thm:n2pr-dec-fset-cpx+1-1}{%
\isa{\isaconst{n{\isadigit{2}}pr}\ {\isacharparenleft}{\kern0pt}{\isasymlambda}\isabound{x}\ \isabound{y}{\isachardot}{\kern0pt}\ {\isasymlbrace}\isaconst{decode}\ {\isacharparenleft}{\kern0pt}\isaconst{cpx}\ \isabound{x}{\isacharparenright}{\kern0pt}{\isasymrbrace}{\isacharparenright}{\kern0pt}}%
}%
\SNIP{Hybrids-Paper-Statements:thm:n2pr-gzBallI+1-0}{%
\isakeywordONE{thm}\isamarkupfalse%
\ n{\isadigit{2}}pr{\isacharunderscore}{\kern0pt}gzBallI%
\isanewline%
}%
\SNIP{Hybrids-Paper-Statements:thm:n2pr-gzBallI+1-1}{%
\isa{{\isasymlbrakk}\isaconst{n{\isadigit{2}}pr}\ {\isacharparenleft}{\kern0pt}{\isasymlambda}\isabound{x}\ \isabound{y}{\isachardot}{\kern0pt}\ {\isasymlbrace}\isavar{a}\ \isabound{x}\ \isabound{y}{\isasymrbrace}{\isacharparenright}{\kern0pt}{\isacharsemicolon}{\kern0pt}\ \isaconst{n{\isadigit{2}}pr}\ {\isacharparenleft}{\kern0pt}{\isasymlambda}\isabound{x}\ \isabound{y}{\isachardot}{\kern0pt}\ {\isasymlbrace}\isavar{g}\ \isabound{x}\ \isabound{y}{\isasymrbrace}{\isacharparenright}{\kern0pt}{\isasymrbrakk}\ {\isasymLongrightarrow}\ \isaconst{n{\isadigit{2}}pr}\ {\isacharparenleft}{\kern0pt}{\isasymlambda}\isabound{x}\ \isabound{y}{\isachardot}{\kern0pt}\ {\isasymlbrace}\isaconst{gset{\isacharunderscore}{\kern0pt}ops{\isachardot}{\kern0pt}sBall}\ \isaconst{gzMem}\ \isaconst{gzAll}\ {\isacharparenleft}{\kern0pt}\isavar{a}\ \isabound{x}\ \isabound{y}{\isacharparenright}{\kern0pt}\ {\isacharparenleft}{\kern0pt}\isavar{g}\ \isabound{x}\ \isabound{y}{\isacharparenright}{\kern0pt}{\isasymrbrace}{\isacharparenright}{\kern0pt}}%
}%
\SNIP{Hybrids-Paper-Statements:thm:n2pr-gzSepI+1-0}{%
\isakeywordONE{thm}\isamarkupfalse%
\ n{\isadigit{2}}pr{\isacharunderscore}{\kern0pt}gzSepI%
\isanewline%
}%
\SNIP{Hybrids-Paper-Statements:thm:n2pr-gzSepI+1-1}{%
\isa{{\isasymlbrakk}\isaconst{n{\isadigit{2}}pr}\ {\isacharparenleft}{\kern0pt}{\isasymlambda}\isabound{x}\ \isabound{y}{\isachardot}{\kern0pt}\ {\isasymlbrace}\isavar{a}\ \isabound{x}\ \isabound{y}{\isasymrbrace}{\isacharparenright}{\kern0pt}{\isacharsemicolon}{\kern0pt}\ \isaconst{n{\isadigit{2}}pr}\ {\isacharparenleft}{\kern0pt}{\isasymlambda}\isabound{x}\ \isabound{y}{\isachardot}{\kern0pt}\ {\isasymlbrace}\isavar{b}\ \isabound{x}\ \isabound{y}{\isasymrbrace}{\isacharparenright}{\kern0pt}{\isasymrbrakk}\ {\isasymLongrightarrow}\ \isaconst{n{\isadigit{2}}pr}\ {\isacharparenleft}{\kern0pt}{\isasymlambda}\isabound{x}\ \isabound{y}{\isachardot}{\kern0pt}\ {\isasymlbrace}\isaconst{gzSep}\ {\isacharparenleft}{\kern0pt}\isavar{a}\ \isabound{x}\ \isabound{y}{\isacharparenright}{\kern0pt}\ {\isacharparenleft}{\kern0pt}\isavar{b}\ \isabound{x}\ \isabound{y}{\isacharparenright}{\kern0pt}{\isasymrbrace}{\isacharparenright}{\kern0pt}}%
}%
\SNIP{Hybrids-Paper-Statements:thm:n2pr-gzf-derives+1-0}{%
\isakeywordONE{thm}\isamarkupfalse%
\ n{\isadigit{2}}pr{\isacharunderscore}{\kern0pt}gzf{\isacharunderscore}{\kern0pt}derives%
\isanewline%
}%
\SNIP{Hybrids-Paper-Statements:thm:n2pr-gzf-derives+1-1}{%
\isa{\isaconst{n{\isadigit{2}}pr}\ {\isacharparenleft}{\kern0pt}{\isasymlambda}\isabound{x}\ \isabound{y}{\isachardot}{\kern0pt}\ {\isasymlbrace}\isaconst{try{\isacharunderscore}{\kern0pt}rule}\ {\isacharparenleft}{\kern0pt}\isaconst{gzf{\isacharunderscore}{\kern0pt}derives}\ \isavar{gp}{\isacharparenright}{\kern0pt}\ \isabound{x}\ \isabound{y}{\isasymrbrace}{\isacharparenright}{\kern0pt}}%
}%
\SNIP{Hybrids-Paper-Statements:thm:n2pr-hstepx-finite+1-0}{%
\isakeywordONE{thm}\isamarkupfalse%
\ n{\isadigit{2}}pr{\isacharunderscore}{\kern0pt}hstepx{\isacharunderscore}{\kern0pt}finite%
\isanewline%
}%
\SNIP{Hybrids-Paper-Statements:thm:n2pr-hstepx-finite+1-1}{%
\isa{{\isasymlbrakk}\isaconst{finite}\ \isavar{E}{\isacharsemicolon}{\kern0pt}\ \isaconst{n{\isadigit{2}}pr}\ {\isacharparenleft}{\kern0pt}{\isasymlambda}\isabound{x}\ \isabound{y}{\isachardot}{\kern0pt}\ {\isasymlbrace}\isavar{c}\ \isabound{x}\ \isabound{y}{\isasymrbrace}{\isacharparenright}{\kern0pt}{\isacharsemicolon}{\kern0pt}\ \isaconst{n{\isadigit{2}}pr}\ {\isacharparenleft}{\kern0pt}{\isasymlambda}\isabound{x}\ \isabound{y}{\isachardot}{\kern0pt}\ {\isasymlbrace}\isavar{c{\isacharprime}{\kern0pt}}\ \isabound{x}\ \isabound{y}{\isasymrbrace}{\isacharparenright}{\kern0pt}{\isasymrbrakk}\ {\isasymLongrightarrow}\ \isaconst{n{\isadigit{2}}pr}\ {\isacharparenleft}{\kern0pt}{\isasymlambda}\isabound{x}\ \isabound{y}{\isachardot}{\kern0pt}\ {\isasymlbrace}\isaconst{hstepx}\ \isavar{E}\ {\isacharparenleft}{\kern0pt}\isavar{c}\ \isabound{x}\ \isabound{y}{\isacharparenright}{\kern0pt}\ {\isacharparenleft}{\kern0pt}\isavar{c{\isacharprime}{\kern0pt}}\ \isabound{x}\ \isabound{y}{\isacharparenright}{\kern0pt}{\isasymrbrace}{\isacharparenright}{\kern0pt}}%
}%
\SNIP{Hybrids-Paper-Statements:thm:n2pr-mem-finite+1-0}{%
\isakeywordONE{thm}\isamarkupfalse%
\ n{\isadigit{2}}pr{\isacharunderscore}{\kern0pt}mem{\isacharunderscore}{\kern0pt}finite%
\isanewline%
}%
\SNIP{Hybrids-Paper-Statements:thm:n2pr-mem-finite+1-1}{%
\isa{{\isasymlbrakk}\isaconst{finite}\ \isavar{E}{\isacharsemicolon}{\kern0pt}\ \isaconst{n{\isadigit{2}}pr}\ \isavar{p}{\isasymrbrakk}\ {\isasymLongrightarrow}\ \isaconst{n{\isadigit{2}}pr}\ {\isacharparenleft}{\kern0pt}{\isasymlambda}\isabound{x}\ \isabound{y}{\isachardot}{\kern0pt}\ {\isasymlbrace}\isavar{p}\ \isabound{x}\ \isabound{y}\ {\isasymin}\ \isavar{E}{\isasymrbrace}{\isacharparenright}{\kern0pt}}%
}%
\SNIP{Hybrids-Paper-Statements:thm:n2pr-wftxI+1-0}{%
\isakeywordONE{thm}\isamarkupfalse%
\ n{\isadigit{2}}pr{\isacharunderscore}{\kern0pt}wftxI%
\isanewline%
}%
\SNIP{Hybrids-Paper-Statements:thm:n2pr-wftxI+1-1}{%
\isa{{\isasymlbrakk}{\isasymAnd}\isabound{p}{\isachardot}{\kern0pt}\ \isaconst{n{\isadigit{2}}pr}\ \isabound{p}\ {\isasymLongrightarrow}\ \isaconst{n{\isadigit{2}}pr}\ {\isacharparenleft}{\kern0pt}{\isasymlambda}\isabound{x}\ \isabound{y}{\isachardot}{\kern0pt}\ {\isasymlbrace}\isabound{p}\ \isabound{x}\ \isabound{y}\ {\isasymin}\ \isavar{E}{\isasymrbrace}{\isacharparenright}{\kern0pt}{\isacharsemicolon}{\kern0pt}\ \isaconst{n{\isadigit{2}}pr}\ {\isacharparenleft}{\kern0pt}{\isasymlambda}\isabound{x}\ \isabound{y}{\isachardot}{\kern0pt}\ {\isasymlbrace}\isavar{t}\ \isabound{x}\ \isabound{y}{\isasymrbrace}{\isacharparenright}{\kern0pt}{\isasymrbrakk}\ {\isasymLongrightarrow}\ \isaconst{n{\isadigit{2}}pr}\ {\isacharparenleft}{\kern0pt}{\isasymlambda}\isabound{x}\ \isabound{y}{\isachardot}{\kern0pt}\ {\isasymlbrace}\isaconst{wftx}\ \isavar{E}\ {\isacharparenleft}{\kern0pt}\isavar{t}\ \isabound{x}\ \isabound{y}{\isacharparenright}{\kern0pt}{\isasymrbrace}{\isacharparenright}{\kern0pt}}%
}%
\SNIP{Hybrids-Paper-Statements:thm:ndFire-andIdxD+1-0}{%
\isakeywordONE{thm}\isamarkupfalse%
\ ndFire{\isacharunderscore}{\kern0pt}andIdxD%
\isanewline%
}%
\SNIP{Hybrids-Paper-Statements:thm:ndFire-andIdxD+1-1}{%
\isa{{\isasymlbrakk}\isavar{{\isasymGamma}}\ {\isasymturnstile}\ \isavar{k}\ \isactrlbold N{\isacharsemicolon}{\kern0pt}\ \isavar{{\isasymGamma}}\ {\isasymturnstile}\ \isaconst{cmp}\ {\isacharparenleft}{\kern0pt}\isaconst{andIdx}\ \isavar{E}\ \isavar{G}{\isacharparenright}{\kern0pt}\ \isactrlbold {\isasymcdot}\ \isaconst{cpPair}\ {\isacharparenleft}{\kern0pt}\isaconst{cpSnd}\ \isavar{k}{\isacharparenright}{\kern0pt}\ {\isacharparenleft}{\kern0pt}\isaconst{cpFst}\ {\isacharparenleft}{\kern0pt}\isaconst{cpFst}\ \isavar{k}{\isacharparenright}{\kern0pt}{\isacharparenright}{\kern0pt}\ \isactrlbold {\isasymcdot}\ \isaconst{cpSnd}\ {\isacharparenleft}{\kern0pt}\isaconst{cpFst}\ \isavar{k}{\isacharparenright}{\kern0pt}\ \isactrlbold {\isasymnoteq}\ \isactrlbold {\isadigit{0}}{\isasymrbrakk}\ {\isasymLongrightarrow}\ \isavar{{\isasymGamma}}\ {\isasymturnstile}\ \isaconst{cmp}\ \isavar{E}\ \isactrlbold {\isasymcdot}\ \isaconst{cpPair}\ {\isacharparenleft}{\kern0pt}\isaconst{cpSnd}\ \isavar{k}{\isacharparenright}{\kern0pt}\ {\isacharparenleft}{\kern0pt}\isaconst{cpFst}\ {\isacharparenleft}{\kern0pt}\isaconst{cpFst}\ \isavar{k}{\isacharparenright}{\kern0pt}{\isacharparenright}{\kern0pt}\ \isactrlbold {\isasymcdot}\ \isaconst{cpSnd}\ {\isacharparenleft}{\kern0pt}\isaconst{cpFst}\ \isavar{k}{\isacharparenright}{\kern0pt}\ \isactrlbold {\isasymnoteq}\ \isactrlbold {\isadigit{0}}}%
}%
\SNIP{Hybrids-Paper-Statements:thm:ndFire-cite1c-andD+1-0}{%
\isakeywordONE{thm}\isamarkupfalse%
\ ndFire{\isacharunderscore}{\kern0pt}cite{\isadigit{1}}c{\isacharunderscore}{\kern0pt}andD%
\isanewline%
}%
\SNIP{Hybrids-Paper-Statements:thm:ndFire-cite1c-andD+1-1}{%
\isa{{\isasymlbrakk}\isavar{{\isasymGamma}}\ {\isasymturnstile}\ \isavar{k}\ \isactrlbold N{\isacharsemicolon}{\kern0pt}\ \isavar{{\isasymGamma}}\ {\isasymturnstile}\ \isaconst{cmp}\ {\isacharparenleft}{\kern0pt}\isaconst{cite{\isadigit{1}}cIdx}\ {\isacharparenleft}{\kern0pt}\isaconst{andIdx}\ \isavar{P}\ \isavar{G}{\isacharparenright}{\kern0pt}{\isacharparenright}{\kern0pt}\ \isactrlbold {\isasymcdot}\ \isaconst{cpPair}\ {\isacharparenleft}{\kern0pt}\isaconst{cpSnd}\ \isavar{k}{\isacharparenright}{\kern0pt}\ {\isacharparenleft}{\kern0pt}\isaconst{cpFst}\ {\isacharparenleft}{\kern0pt}\isaconst{cpFst}\ \isavar{k}{\isacharparenright}{\kern0pt}{\isacharparenright}{\kern0pt}\ \isactrlbold {\isasymcdot}\ \isaconst{cpSnd}\ {\isacharparenleft}{\kern0pt}\isaconst{cpFst}\ \isavar{k}{\isacharparenright}{\kern0pt}\ \isactrlbold {\isasymnoteq}\ \isactrlbold {\isadigit{0}}{\isasymrbrakk}\ {\isasymLongrightarrow}\ \isavar{{\isasymGamma}}\ {\isasymturnstile}\ \isaconst{cmp}\ {\isacharparenleft}{\kern0pt}\isaconst{cite{\isadigit{1}}cIdx}\ \isavar{P}{\isacharparenright}{\kern0pt}\ \isactrlbold {\isasymcdot}\ \isaconst{cpPair}\ {\isacharparenleft}{\kern0pt}\isaconst{cpSnd}\ \isavar{k}{\isacharparenright}{\kern0pt}\ {\isacharparenleft}{\kern0pt}\isaconst{cpFst}\ {\isacharparenleft}{\kern0pt}\isaconst{cpFst}\ \isavar{k}{\isacharparenright}{\kern0pt}{\isacharparenright}{\kern0pt}\ \isactrlbold {\isasymcdot}\ \isaconst{cpSnd}\ {\isacharparenleft}{\kern0pt}\isaconst{cpFst}\ \isavar{k}{\isacharparenright}{\kern0pt}\ \isactrlbold {\isasymnoteq}\ \isactrlbold {\isadigit{0}}}%
}%
\SNIP{Hybrids-Paper-Statements:thm:ofam-ati-premise+1-0}{%
\isakeywordONE{thm}\isamarkupfalse%
\ ofam{\isacharunderscore}{\kern0pt}ati{\isacharunderscore}{\kern0pt}premise%
\isanewline%
}%
\SNIP{Hybrids-Paper-Statements:thm:ofam-ati-premise+1-1}{%
\isa{{\isasymemptyset}\ {\isasymturnstile}\ \isactrlbold A\ \isactrlbold {\isasymcdot}\ {\isacharparenleft}{\kern0pt}\isactrlbold {\isasymlambda}{\isacharparenleft}{\kern0pt}{\isacharparenleft}{\kern0pt}{\isasymupharpoonleft}\isaconst{ofam}\ \isavar{x}{\isacharparenright}{\kern0pt}\ \isactrlbold {\isasymcdot}\ \isactrlbold v\isactrlsub {\isadigit{0}}\ \isactrlbold B{\isacharparenright}{\kern0pt}{\isacharparenright}{\kern0pt}}%
}%
\SNIP{Hybrids-Paper-Statements:thm:ofam-inst-refute+1-0}{%
\isakeywordONE{thm}\isamarkupfalse%
\ ofam{\isacharunderscore}{\kern0pt}inst{\isacharunderscore}{\kern0pt}refute%
\isanewline%
}%
\SNIP{Hybrids-Paper-Statements:thm:ofam-inst-refute+1-1}{%
\isa{\isaconst{sfApp}\ {\isasymlangle}\isavar{x}{\isacharcomma}{\kern0pt}\isavar{x}{\isasymrangle}\ \isavar{n}\ {\isasymnoteq}\ {\isadigit{0}}\ {\isasymLongrightarrow}\ {\isasymemptyset}\ {\isasymturnstile}\ \isactrlbold {\isasymnot}\isaconst{ofam}\ \isavar{x}\ \isactrlbold {\isasymcdot}\ {\isacharparenleft}{\kern0pt}\isactrlbold n\isavar{n}{\isacharparenright}{\kern0pt}}%
}%
\SNIP{Hybrids-Paper-Statements:thm:om-hstep-rev-omv+1-0}{%
\isakeywordONE{thm}\isamarkupfalse%
\ om{\isacharunderscore}{\kern0pt}hstep{\isacharunderscore}{\kern0pt}rev{\isacharunderscore}{\kern0pt}omv%
\isanewline%
}%
\SNIP{Hybrids-Paper-Statements:thm:om-hstep-rev-omv+1-1}{%
\isa{{\isasymlbrakk}\isaconst{hstep}\ \isavar{c}\ \isavar{c{\isacharprime}{\kern0pt}}{\isacharsemicolon}{\kern0pt}\ \isaconst{omv}\ \isavar{c}\ \isavar{r}{\isasymrbrakk}\ {\isasymLongrightarrow}\ \isaconst{omv}\ \isavar{c{\isacharprime}{\kern0pt}}\ \isavar{r}}%
}%
\SNIP{Hybrids-Paper-Statements:thm:om-osr-reflect+1-0}{%
\isakeywordONE{thm}\isamarkupfalse%
\ om{\isacharunderscore}{\kern0pt}osr{\isacharunderscore}{\kern0pt}reflect%
\isanewline%
}%
\SNIP{Hybrids-Paper-Statements:thm:om-osr-reflect+1-1}{%
\isa{{\isasymlbrakk}\isaconst{omh}\ \isavar{t}\ \isavar{w}{\isacharsemicolon}{\kern0pt}\ \isaconst{afree}\ \isavar{t}{\isasymrbrakk}\ {\isasymLongrightarrow}\ {\isacharparenleft}{\kern0pt}{\isasymexists}\isabound{s}{\isachardot}{\kern0pt}\ \isaconst{hev}\ \isabound{s}\ \isavar{t}\ \isavar{w}{\isacharparenright}{\kern0pt}\ {\isasymand}\ \isaconst{rhafree}\ \isavar{w}\isasep\isanewline%
}%
\SNIP{Hybrids-Paper-Statements:thm:om-osr-reflect+1-2}{%
{\isasymlbrakk}\isaconst{omv}\ \isavar{t}\ \isavar{r}{\isacharsemicolon}{\kern0pt}\ \isaconst{afree}\ \isavar{t}{\isasymrbrakk}\ {\isasymLongrightarrow}\ {\isasymexists}\isabound{s}{\isachardot}{\kern0pt}\ \isaconst{osr}\ \isabound{s}\ \isavar{t}\ \isavar{r}}%
}%
\SNIP{Hybrids-Paper-Statements:thm:omv-Aapp-inv+1-0}{%
\isakeywordONE{thm}\isamarkupfalse%
\ omv{\isacharunderscore}{\kern0pt}Aapp{\isacharunderscore}{\kern0pt}inv%
\isanewline%
}%
\SNIP{Hybrids-Paper-Statements:thm:omv-Aapp-inv+1-1}{%
\isa{{\isasymlbrakk}\isaconst{omv}\ {\isacharparenleft}{\kern0pt}\isactrlbold A\ \isactrlbold {\isasymcdot}\ \isavar{u}{\isacharparenright}{\kern0pt}\ \isavar{r}{\isacharsemicolon}{\kern0pt}\ {\isasymlbrakk}\isavar{r}\ {\isacharequal}{\kern0pt}\ {\isasymlbrace}\isaconst{True}{\isasymrbrace}{\isacharsemicolon}{\kern0pt}\ {\isasymAnd}\isabound{n}{\isachardot}{\kern0pt}\ \isaconst{omv}\ {\isacharparenleft}{\kern0pt}\isavar{u}\ \isactrlbold {\isasymcdot}\ {\isacharparenleft}{\kern0pt}\isactrlbold n\isabound{n}{\isacharparenright}{\kern0pt}{\isacharparenright}{\kern0pt}\ {\isasymlbrace}\isaconst{True}{\isasymrbrace}{\isasymrbrakk}\ {\isasymLongrightarrow}\ \isavar{thesis}{\isacharsemicolon}{\kern0pt}\ {\isasymAnd}\isabound{i}{\isachardot}{\kern0pt}\ {\isasymlbrakk}\isavar{r}\ {\isacharequal}{\kern0pt}\ {\isasymlbrace}\isaconst{False}{\isasymrbrace}{\isacharsemicolon}{\kern0pt}\ \isaconst{omv}\ {\isacharparenleft}{\kern0pt}\isavar{u}\ \isactrlbold {\isasymcdot}\ {\isacharparenleft}{\kern0pt}\isactrlbold n\isabound{i}{\isacharparenright}{\kern0pt}{\isacharparenright}{\kern0pt}\ {\isasymlbrace}\isaconst{False}{\isasymrbrace}{\isasymrbrakk}\ {\isasymLongrightarrow}\ \isavar{thesis}{\isasymrbrakk}\ {\isasymLongrightarrow}\ \isavar{thesis}}%
}%
\SNIP{Hybrids-Paper-Statements:thm:omv-all-of-instances+1-0}{%
\isakeywordONE{thm}\isamarkupfalse%
\ omv{\isacharunderscore}{\kern0pt}all{\isacharunderscore}{\kern0pt}of{\isacharunderscore}{\kern0pt}instances%
\isanewline%
}%
\SNIP{Hybrids-Paper-Statements:thm:omv-all-of-instances+1-1}{%
\isa{{\isacharparenleft}{\kern0pt}{\isasymAnd}\isabound{n}{\isachardot}{\kern0pt}\ {\isasymemptyset}\ {\isasymturnstile}\ \isaconst{bsub}\ {\isacharparenleft}{\kern0pt}\isactrlbold n\isabound{n}{\isacharparenright}{\kern0pt}\ \isavar{b}{\isacharparenright}{\kern0pt}\ {\isasymLongrightarrow}\ \isaconst{omv}\ {\isacharparenleft}{\kern0pt}\isactrlbold A\ \isactrlbold {\isasymcdot}\ {\isacharparenleft}{\kern0pt}\isactrlbold {\isasymlambda}\isavar{b}{\isacharparenright}{\kern0pt}{\isacharparenright}{\kern0pt}\ {\isasymlbrace}\isaconst{True}{\isasymrbrace}}%
}%
\SNIP{Hybrids-Paper-Statements:thm:omv-eq-inv+1-0}{%
\isakeywordONE{thm}\isamarkupfalse%
\ omv{\isacharunderscore}{\kern0pt}eq{\isacharunderscore}{\kern0pt}inv%
\isanewline%
}%
\SNIP{Hybrids-Paper-Statements:thm:omv-eq-inv+1-1}{%
\isa{\isaconst{omv}\ {\isacharparenleft}{\kern0pt}\isavar{a}\ \isactrlbold {\isacharequal}{\kern0pt}\ \isavar{b}{\isacharparenright}{\kern0pt}\ \isavar{r}\ {\isasymLongrightarrow}\ {\isasymexists}\isabound{na}\ \isabound{nb}{\isachardot}{\kern0pt}\ \isaconst{omv}\ \isavar{a}\ \isabound{na}\ {\isasymand}\ \isaconst{omv}\ \isavar{b}\ \isabound{nb}\ {\isasymand}\ \isavar{r}\ {\isacharequal}{\kern0pt}\ {\isasymlbrace}\isabound{na}\ {\isacharequal}{\kern0pt}\ \isabound{nb}{\isasymrbrace}}%
}%
\SNIP{Hybrids-Paper-Statements:thm:omv-not-all-witness+1-0}{%
\isakeywordONE{thm}\isamarkupfalse%
\ omv{\isacharunderscore}{\kern0pt}not{\isacharunderscore}{\kern0pt}all{\isacharunderscore}{\kern0pt}witness%
\isanewline%
}%
\SNIP{Hybrids-Paper-Statements:thm:omv-not-all-witness+1-1}{%
\isa{\isaconst{omv}\ {\isacharparenleft}{\kern0pt}\isactrlbold {\isasymnot}\isactrlbold A\ \isactrlbold {\isasymcdot}\ \isavar{u}{\isacharparenright}{\kern0pt}\ {\isasymlbrace}\isaconst{True}{\isasymrbrace}\ {\isasymLongrightarrow}\ {\isasymexists}\isabound{n}{\isachardot}{\kern0pt}\ \isaconst{omv}\ {\isacharparenleft}{\kern0pt}\isavar{u}\ \isactrlbold {\isasymcdot}\ {\isacharparenleft}{\kern0pt}\isactrlbold n\isabound{n}{\isacharparenright}{\kern0pt}{\isacharparenright}{\kern0pt}\ {\isasymlbrace}\isaconst{False}{\isasymrbrace}}%
}%
\SNIP{Hybrids-Paper-Statements:thm:omv-num-inv+1-0}{%
\isakeywordONE{thm}\isamarkupfalse%
\ omv{\isacharunderscore}{\kern0pt}num{\isacharunderscore}{\kern0pt}inv%
\isanewline%
}%
\SNIP{Hybrids-Paper-Statements:thm:omv-num-inv+1-1}{%
\isa{\isaconst{omv}\ {\isacharparenleft}{\kern0pt}\isactrlbold n\isavar{k}{\isacharparenright}{\kern0pt}\ \isavar{r}\ {\isasymLongrightarrow}\ \isavar{r}\ {\isacharequal}{\kern0pt}\ \isavar{k}}%
}%
\SNIP{Hybrids-Paper-Statements:thm:omv-unique+1-0}{%
\isakeywordONE{thm}\isamarkupfalse%
\ omv{\isacharunderscore}{\kern0pt}unique%
\isanewline%
}%
\SNIP{Hybrids-Paper-Statements:thm:omv-unique+1-1}{%
\isa{{\isasymlbrakk}\isaconst{omv}\ \isavar{t}\ \isavar{r}{\isacharsemicolon}{\kern0pt}\ \isaconst{omv}\ \isavar{t}\ \isavar{r{\isacharprime}{\kern0pt}}{\isasymrbrakk}\ {\isasymLongrightarrow}\ \isavar{r{\isacharprime}{\kern0pt}}\ {\isacharequal}{\kern0pt}\ \isavar{r}}%
}%
\SNIP{Hybrids-Paper-Statements:thm:osr-A-app-False-inv+1-0}{%
\isakeywordONE{thm}\isamarkupfalse%
\ osr{\isacharunderscore}{\kern0pt}A{\isacharunderscore}{\kern0pt}app{\isacharunderscore}{\kern0pt}False{\isacharunderscore}{\kern0pt}inv%
\isanewline%
}%
\SNIP{Hybrids-Paper-Statements:thm:osr-A-app-False-inv+1-1}{%
\isa{\isaconst{osr}\ \isavar{s}\ {\isacharparenleft}{\kern0pt}\isactrlbold A\ \isactrlbold {\isasymcdot}\ \isavar{u}{\isacharparenright}{\kern0pt}\ {\isasymlbrace}\isaconst{False}{\isasymrbrace}\ {\isasymLongrightarrow}\ {\isasymexists}\isabound{n}{\isachardot}{\kern0pt}\ {\isasymemptyset}\ {\isasymturnstile}\ \isactrlbold {\isasymnot}\isavar{u}\ \isactrlbold {\isasymcdot}\ {\isacharparenleft}{\kern0pt}\isactrlbold n\isabound{n}{\isacharparenright}{\kern0pt}}%
}%
\SNIP{Hybrids-Paper-Statements:thm:pg-rga-gsem-sound+1-0}{%
\isakeywordONE{thm}\isamarkupfalse%
\ pg{\isacharunderscore}{\kern0pt}rga{\isacharunderscore}{\kern0pt}gsem{\isacharunderscore}{\kern0pt}sound%
\isanewline%
}%
\SNIP{Hybrids-Paper-Statements:thm:pg-rga-gsem-sound+1-1}{%
\isa{\isaconst{gsem{\isacharunderscore}{\kern0pt}sound}\ \isaconst{derives}\ {\isacharparenleft}{\kern0pt}{\isasymlambda}{\isacharunderscore}{\kern0pt}\ {\isacharunderscore}{\kern0pt}\ {\isacharunderscore}{\kern0pt}{\isachardot}{\kern0pt}\ \isaconst{False}{\isacharparenright}{\kern0pt}}%
}%
\SNIP{Hybrids-Paper-Statements:thm:pgf2-C-N+1-0}{%
\isakeywordONE{thm}\isamarkupfalse%
\ pgf{\isadigit{2}}{\isacharunderscore}{\kern0pt}C{\isacharunderscore}{\kern0pt}N%
\isanewline%
}%
\SNIP{Hybrids-Paper-Statements:thm:pgf2-C-N+1-1}{%
\isa{\isavar{{\isasymGamma}}\ {\isasymturnstile}\ \isavar{t}\ \isactrlbold N\ {\isasymLongrightarrow}\ \isavar{{\isasymGamma}}\ {\isasymturnstile}\ \isaconst{pgfC{\isadigit{2}}}\ \isavar{t}\ \isactrlbold N}%
}%
\SNIP{Hybrids-Paper-Statements:thm:pgf2-D+1-0}{%
\isakeywordONE{thm}\isamarkupfalse%
\ pgf{\isadigit{2}}{\isacharunderscore}{\kern0pt}D%
\isanewline%
}%
\SNIP{Hybrids-Paper-Statements:thm:pgf2-D+1-1}{%
\isa{{\isasymlbrakk}\isavar{{\isasymGamma}}\ {\isasymturnstile}\ \isavar{t}\ \isactrlbold N{\isacharsemicolon}{\kern0pt}\ \isavar{{\isasymGamma}}\ {\isasymturnstile}\ \isavar{n}\ \isactrlbold N{\isasymrbrakk}\ {\isasymLongrightarrow}\ \isavar{{\isasymGamma}}\ {\isasymturnstile}\ \isaconst{hcD}\ {\isacharparenleft}{\kern0pt}\isaconst{pgfC{\isadigit{2}}}\ \isavar{t}{\isacharparenright}{\kern0pt}\ \isavar{n}\ \isactrlbold {\isacharequal}{\kern0pt}\ \isaconst{cmp}\ \isaconst{pgfG{\isadigit{2}}}\ \isactrlbold {\isasymcdot}\ \isaconst{cpPair}\ \isavar{t}\ \isavar{t}\ \isactrlbold {\isasymcdot}\ \isavar{n}}%
}%
\SNIP{Hybrids-Paper-Statements:thm:pgf2-D-halt+1-0}{%
\isakeywordONE{thm}\isamarkupfalse%
\ pgf{\isadigit{2}}{\isacharunderscore}{\kern0pt}D{\isacharunderscore}{\kern0pt}halt%
\isanewline%
}%
\SNIP{Hybrids-Paper-Statements:thm:pgf2-D-halt+1-1}{%
\isa{{\isasymlbrakk}\isavar{{\isasymGamma}}\ {\isasymturnstile}\ \isavar{n}\ \isactrlbold N{\isacharsemicolon}{\kern0pt}\ \isavar{{\isasymGamma}}\ {\isasymturnstile}\ \isaconst{cmp}\ \isaconst{sfiApp}\ \isactrlbold {\isasymcdot}\ {\isacharparenleft}{\kern0pt}\isactrlbold n{\isasymlangle}\isavar{x}{\isacharcomma}{\kern0pt}\isavar{x}{\isasymrangle}{\isacharparenright}{\kern0pt}\ \isactrlbold {\isasymcdot}\ \isavar{n}\ \isactrlbold {\isasymnoteq}\ \isactrlbold {\isadigit{0}}{\isasymrbrakk}\ {\isasymLongrightarrow}\ \isavar{{\isasymGamma}}\ {\isasymturnstile}\ \isaconst{hcD}\ {\isacharparenleft}{\kern0pt}\isaconst{pgfC{\isadigit{2}}}\ {\isacharparenleft}{\kern0pt}\isactrlbold n\isavar{x}{\isacharparenright}{\kern0pt}{\isacharparenright}{\kern0pt}\ \isavar{n}\ \isactrlbold {\isacharequal}{\kern0pt}\ \isactrlbold S\ {\isacharparenleft}{\kern0pt}\isactrlbold S\ \isaconst{hcEmpty}{\isacharparenright}{\kern0pt}}%
}%
\SNIP{Hybrids-Paper-Statements:thm:pgf2-D-num+1-0}{%
\isakeywordONE{thm}\isamarkupfalse%
\ pgf{\isadigit{2}}{\isacharunderscore}{\kern0pt}D{\isacharunderscore}{\kern0pt}num%
\isanewline%
}%
\SNIP{Hybrids-Paper-Statements:thm:pgf2-D-num+1-1}{%
\isa{\isavar{{\isasymGamma}}\ {\isasymturnstile}\ \isavar{n}\ \isactrlbold N\ {\isasymLongrightarrow}\ \isavar{{\isasymGamma}}\ {\isasymturnstile}\ \isaconst{hcD}\ {\isacharparenleft}{\kern0pt}\isaconst{pgfC{\isadigit{2}}}\ {\isacharparenleft}{\kern0pt}\isactrlbold n\isavar{x}{\isacharparenright}{\kern0pt}{\isacharparenright}{\kern0pt}\ \isavar{n}\ \isactrlbold {\isacharequal}{\kern0pt}\ \isaconst{cmp}\ \isaconst{pgfG{\isadigit{2}}}\ \isactrlbold {\isasymcdot}\ {\isacharparenleft}{\kern0pt}\isactrlbold n{\isasymlangle}\isavar{x}{\isacharcomma}{\kern0pt}\isavar{x}{\isasymrangle}{\isacharparenright}{\kern0pt}\ \isactrlbold {\isasymcdot}\ \isavar{n}}%
}%
\SNIP{Hybrids-Paper-Statements:thm:pgf2-D-run+1-0}{%
\isakeywordONE{thm}\isamarkupfalse%
\ pgf{\isadigit{2}}{\isacharunderscore}{\kern0pt}D{\isacharunderscore}{\kern0pt}run%
\isanewline%
}%
\SNIP{Hybrids-Paper-Statements:thm:pgf2-D-run+1-1}{%
\isa{{\isasymlbrakk}\isavar{{\isasymGamma}}\ {\isasymturnstile}\ \isavar{n}\ \isactrlbold N{\isacharsemicolon}{\kern0pt}\ \isavar{{\isasymGamma}}\ {\isasymturnstile}\ \isaconst{cmp}\ \isaconst{sfiApp}\ \isactrlbold {\isasymcdot}\ {\isacharparenleft}{\kern0pt}\isactrlbold n{\isasymlangle}\isavar{x}{\isacharcomma}{\kern0pt}\isavar{x}{\isasymrangle}{\isacharparenright}{\kern0pt}\ \isactrlbold {\isasymcdot}\ \isavar{n}\ \isactrlbold {\isacharequal}{\kern0pt}\ \isactrlbold {\isadigit{0}}{\isasymrbrakk}\ {\isasymLongrightarrow}\ \isavar{{\isasymGamma}}\ {\isasymturnstile}\ \isaconst{hcD}\ {\isacharparenleft}{\kern0pt}\isaconst{pgfC{\isadigit{2}}}\ {\isacharparenleft}{\kern0pt}\isactrlbold n\isavar{x}{\isacharparenright}{\kern0pt}{\isacharparenright}{\kern0pt}\ \isavar{n}\ \isactrlbold {\isacharequal}{\kern0pt}\ \isactrlbold S\ \isactrlbold {\isadigit{0}}}%
}%
\SNIP{Hybrids-Paper-Statements:thm:pgf2-E-num+1-0}{%
\isakeywordONE{thm}\isamarkupfalse%
\ pgf{\isadigit{2}}{\isacharunderscore}{\kern0pt}E{\isacharunderscore}{\kern0pt}num%
\isanewline%
}%
\SNIP{Hybrids-Paper-Statements:thm:pgf2-E-num+1-1}{%
\isa{\isavar{{\isasymGamma}}\ {\isasymturnstile}\ \isaconst{hcEmpty}\ \isactrlbold {\isacharequal}{\kern0pt}\ \isactrlbold n\isaconst{pgfE}}%
}%
\SNIP{Hybrids-Paper-Statements:thm:pgf2-closed-mem+1-0}{%
\isakeywordONE{thm}\isamarkupfalse%
\ pgf{\isadigit{2}}{\isacharunderscore}{\kern0pt}closed{\isacharunderscore}{\kern0pt}mem%
\isanewline%
}%
\SNIP{Hybrids-Paper-Statements:thm:pgf2-closed-mem+1-1}{%
\isa{\isaconst{Syntax{\isacharunderscore}{\kern0pt}Term{\isachardot}{\kern0pt}closed}\ {\isacharparenleft}{\kern0pt}\isaconst{hcMem}\ \isaconst{hcEmpty}\ {\isacharparenleft}{\kern0pt}\isaconst{pgfC{\isadigit{2}}}\ {\isacharparenleft}{\kern0pt}\isactrlbold n\isavar{x}{\isacharparenright}{\kern0pt}{\isacharparenright}{\kern0pt}{\isacharparenright}{\kern0pt}}%
}%
\SNIP{Hybrids-Paper-Statements:thm:pgf2-fam-step+1-0}{%
\isakeywordONE{thm}\isamarkupfalse%
\ pgf{\isadigit{2}}{\isacharunderscore}{\kern0pt}fam{\isacharunderscore}{\kern0pt}step%
\isanewline%
}%
\SNIP{Hybrids-Paper-Statements:thm:pgf2-fam-step+1-1}{%
\isa{\isaconst{hstep}\ {\isacharparenleft}{\kern0pt}\isaconst{pgfFam{\isadigit{2}}}\ \isactrlbold {\isasymcdot}\ {\isacharparenleft}{\kern0pt}\isactrlbold n\isavar{x}{\isacharparenright}{\kern0pt}{\isacharparenright}{\kern0pt}\ {\isacharparenleft}{\kern0pt}\isaconst{hcMem}\ \isaconst{hcEmpty}\ {\isacharparenleft}{\kern0pt}\isaconst{pgfC{\isadigit{2}}}\ {\isacharparenleft}{\kern0pt}\isactrlbold n\isavar{x}{\isacharparenright}{\kern0pt}{\isacharparenright}{\kern0pt}{\isacharparenright}{\kern0pt}}%
}%
\SNIP{Hybrids-Paper-Statements:thm:pgf-adi-disj-prop+1-0}{%
\isakeywordONE{thm}\isamarkupfalse%
\ pgf{\isacharunderscore}{\kern0pt}adi{\isacharunderscore}{\kern0pt}disj{\isacharunderscore}{\kern0pt}prop%
\isanewline%
}%
\SNIP{Hybrids-Paper-Statements:thm:pgf-adi-disj-prop+1-1}{%
\isa{\isaconst{prf{\isacharunderscore}{\kern0pt}derives{\isachardot}{\kern0pt}entails}\ \isaconst{adi{\isacharunderscore}{\kern0pt}derives}\ {\isasymemptyset}\ {\isacharparenleft}{\kern0pt}\isavar{a}\ \isactrlbold {\isasymor}\ \isavar{b}{\isacharparenright}{\kern0pt}\ {\isasymLongrightarrow}\ \isaconst{prf{\isacharunderscore}{\kern0pt}derives{\isachardot}{\kern0pt}entails}\ \isaconst{adi{\isacharunderscore}{\kern0pt}derives}\ {\isasymemptyset}\ \isavar{a}\ {\isasymor}\ \isaconst{prf{\isacharunderscore}{\kern0pt}derives{\isachardot}{\kern0pt}entails}\ \isaconst{adi{\isacharunderscore}{\kern0pt}derives}\ {\isasymemptyset}\ \isavar{b}}%
}%
\SNIP{Hybrids-Paper-Statements:thm:pgf-adi-gstep+1-0}{%
\isakeywordONE{thm}\isamarkupfalse%
\ pgf{\isacharunderscore}{\kern0pt}adi{\isacharunderscore}{\kern0pt}gstep%
\isanewline%
}%
\SNIP{Hybrids-Paper-Statements:thm:pgf-adi-gstep+1-1}{%
\isa{\isaconst{gstep{\isacharunderscore}{\kern0pt}gfix}\ \isaconst{adi{\isacharunderscore}{\kern0pt}derives}}%
}%
\SNIP{Hybrids-Paper-Statements:thm:pgf-adi-inst-iga+1-0}{%
\isakeywordONE{thm}\isamarkupfalse%
\ pgf{\isacharunderscore}{\kern0pt}adi{\isacharunderscore}{\kern0pt}inst{\isacharunderscore}{\kern0pt}iga%
\isanewline%
}%
\SNIP{Hybrids-Paper-Statements:thm:pgf-adi-inst-iga+1-1}{%
\isa{{\isasymlbrakk}\isaconst{wft}\ \isavar{u}{\isacharsemicolon}{\kern0pt}\ \isaconst{Syntax{\isacharunderscore}{\kern0pt}Term{\isachardot}{\kern0pt}closed}\ \isavar{u}{\isacharsemicolon}{\kern0pt}\ \isaconst{omv}\ {\isacharparenleft}{\kern0pt}\isaconst{adiW}\ \isavar{F}\ \isavar{u}{\isacharparenright}{\kern0pt}\ {\isasymlbrace}\isaconst{True}{\isasymrbrace}{\isasymrbrakk}\ {\isasymLongrightarrow}\ \isaconst{prf{\isacharunderscore}{\kern0pt}derives{\isachardot}{\kern0pt}entails}\ \isaconst{gi{\isachardot}{\kern0pt}derives}\ {\isasymemptyset}\ {\isacharparenleft}{\kern0pt}\isavar{u}\ \isactrlbold {\isasymcdot}\ {\isacharparenleft}{\kern0pt}\isactrlbold n\isavar{n}{\isacharparenright}{\kern0pt}{\isacharparenright}{\kern0pt}}%
}%
\SNIP{Hybrids-Paper-Statements:thm:pgf-adi-no-fict+1-0}{%
\isakeywordONE{thm}\isamarkupfalse%
\ pgf{\isacharunderscore}{\kern0pt}adi{\isacharunderscore}{\kern0pt}no{\isacharunderscore}{\kern0pt}fict%
\isanewline%
}%
\SNIP{Hybrids-Paper-Statements:thm:pgf-adi-no-fict+1-1}{%
\isa{{\isasymnot}\ \isaconst{kst{\isacharunderscore}{\kern0pt}fict}\ {\isacharparenleft}{\kern0pt}\isaconst{prf{\isacharunderscore}{\kern0pt}derives{\isachardot}{\kern0pt}entails}\ \isaconst{adi{\isacharunderscore}{\kern0pt}derives}{\isacharparenright}{\kern0pt}\ \isavar{{\isasymphi}}}%
}%
\SNIP{Hybrids-Paper-Statements:thm:pgf-adi-not-all-witness+1-0}{%
\isakeywordONE{thm}\isamarkupfalse%
\ pgf{\isacharunderscore}{\kern0pt}adi{\isacharunderscore}{\kern0pt}not{\isacharunderscore}{\kern0pt}all{\isacharunderscore}{\kern0pt}witness%
\isanewline%
}%
\SNIP{Hybrids-Paper-Statements:thm:pgf-adi-not-all-witness+1-1}{%
\isa{\isaconst{prf{\isacharunderscore}{\kern0pt}derives{\isachardot}{\kern0pt}entails}\ \isaconst{adi{\isacharunderscore}{\kern0pt}derives}\ {\isasymemptyset}\ {\isacharparenleft}{\kern0pt}\isactrlbold {\isasymnot}\isactrlbold A\ \isactrlbold {\isasymcdot}\ \isavar{u}{\isacharparenright}{\kern0pt}\ {\isasymLongrightarrow}\ {\isasymexists}\isabound{n}{\isachardot}{\kern0pt}\ \isaconst{prf{\isacharunderscore}{\kern0pt}derives{\isachardot}{\kern0pt}entails}\ \isaconst{adi{\isacharunderscore}{\kern0pt}derives}\ {\isasymemptyset}\ {\isacharparenleft}{\kern0pt}\isactrlbold {\isasymnot}\isavar{u}\ \isactrlbold {\isasymcdot}\ {\isacharparenleft}{\kern0pt}\isactrlbold n\isabound{n}{\isacharparenright}{\kern0pt}{\isacharparenright}{\kern0pt}}%
}%
\SNIP{Hybrids-Paper-Statements:thm:pgf-adi-step-gowsjt+1-0}{%
\isakeywordONE{thm}\isamarkupfalse%
\ pgf{\isacharunderscore}{\kern0pt}adi{\isacharunderscore}{\kern0pt}step{\isacharunderscore}{\kern0pt}gowsjt%
\isanewline%
}%
\SNIP{Hybrids-Paper-Statements:thm:pgf-adi-step-gowsjt+1-1}{%
\isa{{\isasymlbrakk}\isaconst{adi{\isacharunderscore}{\kern0pt}step}\ \isavar{P}\ \isavar{H}\ \isavar{c}{\isacharsemicolon}{\kern0pt}\ \isaconst{prf{\isacharunderscore}{\kern0pt}derives{\isachardot}{\kern0pt}valid}\ \isaconst{adi{\isacharunderscore}{\kern0pt}derives}\ \isavar{P}{\isacharsemicolon}{\kern0pt}\ {\isasymAnd}\isabound{H{\isacharprime}{\kern0pt}}\ \isabound{c{\isacharprime}{\kern0pt}}{\isachardot}{\kern0pt}\ {\isasymlbrakk}\isavar{P}\ {\isasymC}{\isasymlbrakk}\isabound{H{\isacharprime}{\kern0pt}}\ {\isasymturnstile}\ \isabound{c{\isacharprime}{\kern0pt}}{\isasymrbrakk}{\isacharsemicolon}{\kern0pt}\ \isaconst{wfc}\ \isabound{H{\isacharprime}{\kern0pt}}{\isasymrbrakk}\ {\isasymLongrightarrow}\ \isaconst{gsem{\isachardot}{\kern0pt}gowsjt}\ \isaconst{adi{\isacharunderscore}{\kern0pt}derives}\ \isabound{H{\isacharprime}{\kern0pt}}\ \isabound{c{\isacharprime}{\kern0pt}}{\isacharsemicolon}{\kern0pt}\ \isaconst{wfc}\ \isavar{H}{\isasymrbrakk}\ {\isasymLongrightarrow}\ \isaconst{gsem{\isachardot}{\kern0pt}gowsjt}\ \isaconst{adi{\isacharunderscore}{\kern0pt}derives}\ \isavar{H}\ \isavar{c}}%
}%
\SNIP{Hybrids-Paper-Statements:thm:pgf-adrW-closed+1-0}{%
\isakeywordONE{thm}\isamarkupfalse%
\ pgf{\isacharunderscore}{\kern0pt}adrW{\isacharunderscore}{\kern0pt}closed%
\isanewline%
}%
\SNIP{Hybrids-Paper-Statements:thm:pgf-adrW-closed+1-1}{%
\isa{\isaconst{Syntax{\isacharunderscore}{\kern0pt}Term{\isachardot}{\kern0pt}closed}\ {\isacharparenleft}{\kern0pt}\isaconst{adrW}\ \isavar{F}\ \isavar{u}{\isacharparenright}{\kern0pt}}%
}%
\SNIP{Hybrids-Paper-Statements:thm:pgf-adr-cert+1-0}{%
\isakeywordONE{thm}\isamarkupfalse%
\ pgf{\isacharunderscore}{\kern0pt}adr{\isacharunderscore}{\kern0pt}cert%
\isanewline%
}%
\SNIP{Hybrids-Paper-Statements:thm:pgf-adr-cert+1-1}{%
\isa{{\isasymlbrakk}\isaconst{wft}\ \isavar{u}{\isacharsemicolon}{\kern0pt}\ \isaconst{Syntax{\isacharunderscore}{\kern0pt}Term{\isachardot}{\kern0pt}closed}\ \isavar{u}{\isacharsemicolon}{\kern0pt}\ \isaconst{gsem{\isachardot}{\kern0pt}gwosr}\ \isaconst{adr{\isacharunderscore}{\kern0pt}derives}\ \isavar{s}\ {\isacharparenleft}{\kern0pt}\isaconst{adrW}\ \isavar{F}\ \isavar{u}{\isacharparenright}{\kern0pt}\ {\isasymlbrace}\isaconst{True}{\isasymrbrace}{\isasymrbrakk}\ {\isasymLongrightarrow}\ {\isasymexists}\isabound{P}{\isachardot}{\kern0pt}\ \isaconst{prf{\isacharunderscore}{\kern0pt}derives{\isachardot}{\kern0pt}proves}\ \isaconst{adr{\isacharunderscore}{\kern0pt}derives}\ \isabound{P}\ {\isacharbraceleft}{\kern0pt}{\isacharbar}{\kern0pt}\isactrlbold v\isactrlsub {\isadigit{0}}\ \isactrlbold N{\isacharbar}{\kern0pt}{\isacharbraceright}{\kern0pt}\ {\isacharparenleft}{\kern0pt}{\isacharparenleft}{\kern0pt}{\isasymupharpoonleft}\isavar{u}{\isacharparenright}{\kern0pt}\ \isactrlbold {\isasymcdot}\ \isactrlbold v\isactrlsub {\isadigit{0}}{\isacharparenright}{\kern0pt}}%
}%
\SNIP{Hybrids-Paper-Statements:thm:pgf-adr-gstep+1-0}{%
\isakeywordONE{thm}\isamarkupfalse%
\ pgf{\isacharunderscore}{\kern0pt}adr{\isacharunderscore}{\kern0pt}gstep%
\isanewline%
}%
\SNIP{Hybrids-Paper-Statements:thm:pgf-adr-gstep+1-1}{%
\isa{\isaconst{GCalc{\isachardot}{\kern0pt}gstep}\ \isaconst{adr{\isacharunderscore}{\kern0pt}derives}}%
}%
\SNIP{Hybrids-Paper-Statements:thm:pgf-adr-inst-gwosr+1-0}{%
\isakeywordONE{thm}\isamarkupfalse%
\ pgf{\isacharunderscore}{\kern0pt}adr{\isacharunderscore}{\kern0pt}inst{\isacharunderscore}{\kern0pt}gwosr%
\isanewline%
}%
\SNIP{Hybrids-Paper-Statements:thm:pgf-adr-inst-gwosr+1-1}{%
\isa{{\isasymlbrakk}\isaconst{wft}\ \isavar{u}{\isacharsemicolon}{\kern0pt}\ \isaconst{Syntax{\isacharunderscore}{\kern0pt}Term{\isachardot}{\kern0pt}closed}\ \isavar{u}{\isacharsemicolon}{\kern0pt}\ \isaconst{gsem{\isachardot}{\kern0pt}gwosr}\ \isaconst{adr{\isacharunderscore}{\kern0pt}derives}\ \isavar{s}\ {\isacharparenleft}{\kern0pt}\isaconst{adrW}\ \isavar{F}\ \isavar{u}{\isacharparenright}{\kern0pt}\ {\isasymlbrace}\isaconst{True}{\isasymrbrace}{\isasymrbrakk}\ {\isasymLongrightarrow}\ {\isasymexists}\isabound{sn}{\isachardot}{\kern0pt}\ \isaconst{gsem{\isachardot}{\kern0pt}gwosr}\ \isaconst{adr{\isacharunderscore}{\kern0pt}derives}\ \isabound{sn}\ {\isacharparenleft}{\kern0pt}\isavar{u}\ \isactrlbold {\isasymcdot}\ {\isacharparenleft}{\kern0pt}\isactrlbold n\isavar{n}{\isacharparenright}{\kern0pt}{\isacharparenright}{\kern0pt}\ {\isasymlbrace}\isaconst{True}{\isasymrbrace}}%
}%
\SNIP{Hybrids-Paper-Statements:thm:pgf-adr-inst-rga+1-0}{%
\isakeywordONE{thm}\isamarkupfalse%
\ pgf{\isacharunderscore}{\kern0pt}adr{\isacharunderscore}{\kern0pt}inst{\isacharunderscore}{\kern0pt}rga%
\isanewline%
}%
\SNIP{Hybrids-Paper-Statements:thm:pgf-adr-inst-rga+1-1}{%
\isa{{\isasymlbrakk}\isaconst{wft}\ \isavar{u}{\isacharsemicolon}{\kern0pt}\ \isaconst{Syntax{\isacharunderscore}{\kern0pt}Term{\isachardot}{\kern0pt}closed}\ \isavar{u}{\isacharsemicolon}{\kern0pt}\ \isaconst{omv}\ {\isacharparenleft}{\kern0pt}\isaconst{adrW}\ \isavar{F}\ \isavar{u}{\isacharparenright}{\kern0pt}\ {\isasymlbrace}\isaconst{True}{\isasymrbrace}{\isasymrbrakk}\ {\isasymLongrightarrow}\ {\isasymemptyset}\ {\isasymturnstile}\ \isavar{u}\ \isactrlbold {\isasymcdot}\ {\isacharparenleft}{\kern0pt}\isactrlbold n\isavar{n}{\isacharparenright}{\kern0pt}}%
}%
\SNIP{Hybrids-Paper-Statements:thm:pgf-adr-step-gowsjt+1-0}{%
\isakeywordONE{thm}\isamarkupfalse%
\ pgf{\isacharunderscore}{\kern0pt}adr{\isacharunderscore}{\kern0pt}step{\isacharunderscore}{\kern0pt}gowsjt%
\isanewline%
}%
\SNIP{Hybrids-Paper-Statements:thm:pgf-adr-step-gowsjt+1-1}{%
\isa{{\isasymlbrakk}\isaconst{adr{\isacharunderscore}{\kern0pt}step}\ \isavar{P}\ \isavar{H}\ \isavar{c}{\isacharsemicolon}{\kern0pt}\ \isaconst{prf{\isacharunderscore}{\kern0pt}derives{\isachardot}{\kern0pt}valid}\ \isaconst{adr{\isacharunderscore}{\kern0pt}derives}\ \isavar{P}{\isacharsemicolon}{\kern0pt}\ {\isasymAnd}\isabound{H{\isacharprime}{\kern0pt}}\ \isabound{c{\isacharprime}{\kern0pt}}{\isachardot}{\kern0pt}\ {\isasymlbrakk}\isavar{P}\ {\isasymC}{\isasymlbrakk}\isabound{H{\isacharprime}{\kern0pt}}\ {\isasymturnstile}\ \isabound{c{\isacharprime}{\kern0pt}}{\isasymrbrakk}{\isacharsemicolon}{\kern0pt}\ \isaconst{wfc}\ \isabound{H{\isacharprime}{\kern0pt}}{\isasymrbrakk}\ {\isasymLongrightarrow}\ \isaconst{gsem{\isachardot}{\kern0pt}gowsjt}\ \isaconst{adr{\isacharunderscore}{\kern0pt}derives}\ \isabound{H{\isacharprime}{\kern0pt}}\ \isabound{c{\isacharprime}{\kern0pt}}{\isacharsemicolon}{\kern0pt}\ \isaconst{wfc}\ \isavar{H}{\isasymrbrakk}\ {\isasymLongrightarrow}\ \isaconst{gsem{\isachardot}{\kern0pt}gowsjt}\ \isaconst{adr{\isacharunderscore}{\kern0pt}derives}\ \isavar{H}\ \isavar{c}}%
}%
\SNIP{Hybrids-Paper-Statements:thm:pgf-ofam-step+1-0}{%
\isakeywordONE{thm}\isamarkupfalse%
\ pgf{\isacharunderscore}{\kern0pt}ofam{\isacharunderscore}{\kern0pt}step%
\isanewline%
}%
\SNIP{Hybrids-Paper-Statements:thm:pgf-ofam-step+1-1}{%
\isa{\isaconst{wft}\ \isavar{j}\ {\isasymLongrightarrow}\ \isaconst{hstep}\ {\isacharparenleft}{\kern0pt}\isaconst{ofam}\ \isavar{x}\ \isactrlbold {\isasymcdot}\ \isavar{j}{\isacharparenright}{\kern0pt}\ {\isacharparenleft}{\kern0pt}\isaconst{cmp}\ \isaconst{sfiApp}\ \isactrlbold {\isasymcdot}\ {\isacharparenleft}{\kern0pt}\isactrlbold n{\isasymlangle}\isavar{x}{\isacharcomma}{\kern0pt}\isavar{x}{\isasymrangle}{\isacharparenright}{\kern0pt}\ \isactrlbold {\isasymcdot}\ \isavar{j}\ \isactrlbold {\isacharequal}{\kern0pt}\ \isactrlbold {\isadigit{0}}{\isacharparenright}{\kern0pt}}%
}%
\SNIP{Hybrids-Paper-Statements:thm:renp-ent-ouniv+1-0}{%
\isakeywordONE{thm}\isamarkupfalse%
\ renp{\isacharunderscore}{\kern0pt}ent{\isacharunderscore}{\kern0pt}ouniv%
\isanewline%
}%
\SNIP{Hybrids-Paper-Statements:thm:renp-ent-ouniv+1-1}{%
\isa{\isaconst{renp}\ {\isacharparenleft}{\kern0pt}{\isasymlambda}\isabound{z}{\isachardot}{\kern0pt}\ \isavar{ent}\ {\isacharparenleft}{\kern0pt}\isaconst{decode}\ {\isacharparenleft}{\kern0pt}\isaconst{cpx}\ \isabound{z}{\isacharparenright}{\kern0pt}{\isacharparenright}{\kern0pt}\ {\isacharparenleft}{\kern0pt}\isaconst{decode}\ {\isacharparenleft}{\kern0pt}\isaconst{cpy}\ \isabound{z}{\isacharparenright}{\kern0pt}{\isacharparenright}{\kern0pt}{\isacharparenright}{\kern0pt}\ {\isasymLongrightarrow}\ \isaconst{renp}\ {\isacharparenleft}{\kern0pt}{\isasymlambda}\isabound{x}{\isachardot}{\kern0pt}\ \isavar{ent}\ {\isasymemptyset}\ {\isacharparenleft}{\kern0pt}\isaconst{ouniv}\ \isabound{x}{\isacharparenright}{\kern0pt}{\isacharparenright}{\kern0pt}}%
}%
\SNIP{Hybrids-Paper-Statements:thm:omv-ouniv-iff+1-0}{%
\isakeywordONE{thm}\isamarkupfalse%
\ omv{\isacharunderscore}{\kern0pt}ouniv{\isacharunderscore}{\kern0pt}iff%
\isanewline%
}%
\SNIP{Hybrids-Paper-Statements:thm:omv-ouniv-iff+1-1}{%
\isa{\isaconst{omv}\ {\isacharparenleft}{\kern0pt}\isaconst{ouniv}\ \isavar{x}{\isacharparenright}{\kern0pt}\ {\isasymlbrace}\isaconst{True}{\isasymrbrace}\ {\isacharequal}{\kern0pt}\ {\isacharparenleft}{\kern0pt}\isavar{x}\ {\isasymin}\ {\isacharminus}{\kern0pt}\ \isaconst{diagK}{\isacharparenright}{\kern0pt}}%
}%
\SNIP{Hybrids-Paper-Statements:thm:rku-read-rim-host-top+1-0}{%
\isakeywordONE{thm}\isamarkupfalse%
\ rku{\isacharunderscore}{\kern0pt}read{\isacharunderscore}{\kern0pt}rim{\isacharunderscore}{\kern0pt}host{\isacharunderscore}{\kern0pt}top%
\isanewline%
}%
\SNIP{Hybrids-Paper-Statements:thm:rku-read-rim-host-top+1-1}{%
\isa{\isaconst{rim{\isacharunderscore}{\kern0pt}host{\isacharunderscore}{\kern0pt}top}\ {\isacharparenleft}{\kern0pt}\isaconst{wftx}\ \isaconst{rku{\isacharunderscore}{\kern0pt}E}{\isacharparenright}{\kern0pt}\ {\isacharparenleft}{\kern0pt}\isaconst{hstepx}\ \isaconst{rku{\isacharunderscore}{\kern0pt}E}{\isacharparenright}{\kern0pt}\ {\isacharparenleft}{\kern0pt}\isaconst{prf{\isacharunderscore}{\kern0pt}derives{\isachardot}{\kern0pt}entails}\ {\isacharparenleft}{\kern0pt}\isaconst{sri{\isacharunderscore}{\kern0pt}host{\isachardot}{\kern0pt}sri{\isacharunderscore}{\kern0pt}derives}\ \isaconst{rku{\isacharunderscore}{\kern0pt}E}\ \isaconst{rku{\isacharunderscore}{\kern0pt}ar}\ \isaconst{rku{\isacharunderscore}{\kern0pt}ante}\ \isaconst{sri{\isacharunderscore}{\kern0pt}noX}\ {\isacharparenleft}{\kern0pt}{\isasymlambda}{\isacharunderscore}{\kern0pt}\ {\isacharunderscore}{\kern0pt}{\isachardot}{\kern0pt}\ {\isacharbrackleft}{\kern0pt}{\isacharbrackright}{\kern0pt}{\isacharparenright}{\kern0pt}{\isacharparenright}{\kern0pt}{\isacharparenright}{\kern0pt}\ \isaconst{rku{\isacharunderscore}{\kern0pt}impU}}%
}%
\SNIP{Hybrids-Paper-Statements:thm:sri-host-empty+1-0}{%
\isakeywordONE{thm}\isamarkupfalse%
\ sri{\isacharunderscore}{\kern0pt}host{\isacharunderscore}{\kern0pt}empty%
\isanewline%
}%
\SNIP{Hybrids-Paper-Statements:thm:sri-host-empty+1-1}{%
\isa{\isaconst{sri{\isacharunderscore}{\kern0pt}host}\ \isaconst{sri{\isacharunderscore}{\kern0pt}nlt}\ \isaconst{sri{\isacharunderscore}{\kern0pt}nR}\ {\isacharbraceleft}{\kern0pt}{\isacharbraceright}{\kern0pt}\ \isavar{ar}\ \isavar{lv}\ \isavar{ante}\ \isaconst{sri{\isacharunderscore}{\kern0pt}noX}}%
}%
\SNIP{Hybrids-Paper-Statements:thm:sri-host-tiny+1-0}{%
\isakeywordONE{thm}\isamarkupfalse%
\ sri{\isacharunderscore}{\kern0pt}host{\isacharunderscore}{\kern0pt}tiny%
\isanewline%
}%
\SNIP{Hybrids-Paper-Statements:thm:sri-host-tiny+1-1}{%
\isa{\isaconst{sri{\isacharunderscore}{\kern0pt}host}\ \isaconst{sri{\isacharunderscore}{\kern0pt}nlt}\ \isaconst{sri{\isacharunderscore}{\kern0pt}nR}\ {\isacharbraceleft}{\kern0pt}{\isadigit{1}}{\isadigit{0}}{\isacharbraceright}{\kern0pt}\ {\isacharparenleft}{\kern0pt}{\isasymlambda}{\isacharunderscore}{\kern0pt}{\isachardot}{\kern0pt}\ {\isadigit{1}}{\isacharparenright}{\kern0pt}\ {\isacharparenleft}{\kern0pt}{\isasymlambda}{\isacharunderscore}{\kern0pt}{\isachardot}{\kern0pt}\ {\isadigit{0}}{\isacharparenright}{\kern0pt}\ \isaconst{sri{\isacharunderscore}{\kern0pt}tiny{\isacharunderscore}{\kern0pt}ante}\ \isaconst{sri{\isacharunderscore}{\kern0pt}noX}}%
}%
\SNIP{Hybrids-Paper-Statements:thm:sri-host-two+1-0}{%
\isakeywordONE{thm}\isamarkupfalse%
\ sri{\isacharunderscore}{\kern0pt}host{\isacharunderscore}{\kern0pt}two%
\isanewline%
}%
\SNIP{Hybrids-Paper-Statements:thm:sri-host-two+1-1}{%
\isa{\isaconst{sri{\isacharunderscore}{\kern0pt}host}\ \isaconst{sri{\isacharunderscore}{\kern0pt}nlt}\ \isaconst{sri{\isacharunderscore}{\kern0pt}nR}\ {\isacharbraceleft}{\kern0pt}{\isadigit{1}}{\isadigit{0}}{\isacharcomma}{\kern0pt}\ {\isadigit{1}}{\isadigit{1}}{\isacharbraceright}{\kern0pt}\ {\isacharparenleft}{\kern0pt}{\isasymlambda}{\isacharunderscore}{\kern0pt}{\isachardot}{\kern0pt}\ {\isadigit{1}}{\isacharparenright}{\kern0pt}\ \isaconst{sri{\isacharunderscore}{\kern0pt}two{\isacharunderscore}{\kern0pt}lv}\ \isaconst{sri{\isacharunderscore}{\kern0pt}two{\isacharunderscore}{\kern0pt}ante}\ \isaconst{sri{\isacharunderscore}{\kern0pt}noX}}%
}%
\SNIP{Hybrids-Paper-Statements:thm:rga-complete-open+1-0}{%
\isakeywordONE{thm}\isamarkupfalse%
\ rga{\isacharunderscore}{\kern0pt}complete{\isacharunderscore}{\kern0pt}open%
\isanewline%
}%
\SNIP{Hybrids-Paper-Statements:thm:rga-complete-open+1-1}{%
\isa{{\isasymlbrakk}\isaconst{wft}\ \isavar{c}{\isacharsemicolon}{\kern0pt}\ \isaconst{osr}\ \isavar{s}\ \isavar{c}\ {\isasymlbrace}\isaconst{True}{\isasymrbrace}{\isasymrbrakk}\ {\isasymLongrightarrow}\ {\isasymemptyset}\ {\isasymturnstile}\ \isavar{c}}%
}%
\SNIP{Hybrids-Paper-Statements:thm:rga-consistent+1-0}{%
\isakeywordONE{thm}\isamarkupfalse%
\ rga{\isacharunderscore}{\kern0pt}consistent%
\isanewline%
}%
\SNIP{Hybrids-Paper-Statements:thm:rga-consistent+1-1}{%
\isa{{\isasymlbrakk}{\isasymemptyset}\ {\isasymturnstile}\ \isavar{c}{\isacharsemicolon}{\kern0pt}\ {\isasymemptyset}\ {\isasymturnstile}\ \isactrlbold {\isasymnot}\isavar{c}{\isasymrbrakk}\ {\isasymLongrightarrow}\ \isaconst{False}}%
}%
\SNIP{Hybrids-Paper-Statements:thm:rga-derives-gzf+1-0}{%
\isakeywordONE{thm}\isamarkupfalse%
\ rga{\isacharunderscore}{\kern0pt}derives{\isacharunderscore}{\kern0pt}gzf%
\isanewline%
}%
\SNIP{Hybrids-Paper-Statements:thm:rga-derives-gzf+1-1}{%
\isa{{\isasymlbrakk}\isavar{P}\ {\isasymD}{\isasymlbrakk}\isavar{{\isasymGamma}}\ {\isasymturnstile}\ \isavar{c}{\isasymrbrakk}{\isacharsemicolon}{\kern0pt}\ {\isasymAnd}\isabound{G}\ \isabound{d}{\isachardot}{\kern0pt}\ \isavar{P}\ {\isasymC}{\isasymlbrakk}\isabound{G}\ {\isasymturnstile}\ \isabound{d}{\isasymrbrakk}\ {\isasymLongrightarrow}\ \isaconst{gzf{\isacharunderscore}{\kern0pt}ent}\ \isavar{gp}\ \isabound{G}\ \isabound{d}{\isasymrbrakk}\ {\isasymLongrightarrow}\ \isaconst{gzf{\isacharunderscore}{\kern0pt}ent}\ \isavar{gp}\ \isavar{{\isasymGamma}}\ \isavar{c}}%
}%
\SNIP{Hybrids-Paper-Statements:thm:rga-entails-re+1-0}{%
\isakeywordONE{thm}\isamarkupfalse%
\ rga{\isacharunderscore}{\kern0pt}entails{\isacharunderscore}{\kern0pt}re%
\isanewline%
}%
\SNIP{Hybrids-Paper-Statements:thm:rga-entails-re+1-1}{%
\isa{\isaconst{renp}\ {\isacharparenleft}{\kern0pt}{\isasymlambda}\isabound{z}{\isachardot}{\kern0pt}\ \isaconst{decode}\ {\isacharparenleft}{\kern0pt}\isaconst{cpx}\ \isabound{z}{\isacharparenright}{\kern0pt}\ {\isasymturnstile}\ \isaconst{decode}\ {\isacharparenleft}{\kern0pt}\isaconst{cpy}\ \isabound{z}{\isacharparenright}{\kern0pt}{\isacharparenright}{\kern0pt}}%
}%
\SNIP{Hybrids-Paper-Statements:thm:rga-goedel2+1-0}{%
\isakeywordONE{thm}\isamarkupfalse%
\ rga{\isacharunderscore}{\kern0pt}goedel{\isadigit{2}}%
\isanewline%
}%
\SNIP{Hybrids-Paper-Statements:thm:rga-goedel2+1-1}{%
\isa{{\isasymnot}\ {\isasymemptyset}\ {\isasymturnstile}\ \isaconst{ConRGA}}%
}%
\SNIP{Hybrids-Paper-Statements:thm:rga-gsem-sound+1-0}{%
\isakeywordONE{thm}\isamarkupfalse%
\ rga{\isacharunderscore}{\kern0pt}gsem{\isacharunderscore}{\kern0pt}sound%
\isanewline%
}%
\SNIP{Hybrids-Paper-Statements:thm:rga-gsem-sound+1-1}{%
\isa{\isaconst{gsem{\isacharunderscore}{\kern0pt}sound}\ \isaconst{derives}\ {\isacharparenleft}{\kern0pt}{\isasymlambda}{\isacharunderscore}{\kern0pt}\ {\isacharunderscore}{\kern0pt}\ {\isacharunderscore}{\kern0pt}{\isachardot}{\kern0pt}\ \isaconst{False}{\isacharparenright}{\kern0pt}}%
}%
\SNIP{Hybrids-Paper-Statements:thm:rga-not-all-witness+1-0}{%
\isakeywordONE{thm}\isamarkupfalse%
\ rga{\isacharunderscore}{\kern0pt}not{\isacharunderscore}{\kern0pt}all{\isacharunderscore}{\kern0pt}witness%
\isanewline%
}%
\SNIP{Hybrids-Paper-Statements:thm:rga-not-all-witness+1-1}{%
\isa{{\isasymemptyset}\ {\isasymturnstile}\ \isactrlbold {\isasymnot}\isactrlbold A\ \isactrlbold {\isasymcdot}\ \isavar{u}\ {\isasymLongrightarrow}\ {\isasymexists}\isabound{n}{\isachardot}{\kern0pt}\ {\isasymemptyset}\ {\isasymturnstile}\ \isactrlbold {\isasymnot}\isavar{u}\ \isactrlbold {\isasymcdot}\ {\isacharparenleft}{\kern0pt}\isactrlbold n\isabound{n}{\isacharparenright}{\kern0pt}}%
}%
\SNIP{Hybrids-Paper-Statements:thm:rga-omega-sound+1-0}{%
\isakeywordONE{thm}\isamarkupfalse%
\ rga{\isacharunderscore}{\kern0pt}omega{\isacharunderscore}{\kern0pt}sound%
\isanewline%
}%
\SNIP{Hybrids-Paper-Statements:thm:rga-omega-sound+1-1}{%
\isa{{\isasymlbrakk}\isavar{{\isasymGamma}}\ {\isasymturnstile}\ \isavar{c}{\isacharsemicolon}{\kern0pt}\ \isaconst{wfc}\ \isavar{{\isasymGamma}}{\isacharsemicolon}{\kern0pt}\ {\isasymAnd}\isabound{g}{\isachardot}{\kern0pt}\ \isabound{g}\ {\isacharbar}{\kern0pt}{\isasymin}{\isacharbar}{\kern0pt}\ \isavar{{\isasymGamma}}\ {\isasymLongrightarrow}\ \isaconst{omv}\ \isabound{g}\ {\isasymlbrace}\isaconst{True}{\isasymrbrace}{\isasymrbrakk}\ {\isasymLongrightarrow}\ \isaconst{omv}\ \isavar{c}\ {\isasymlbrace}\isaconst{True}{\isasymrbrace}}%
}%
\SNIP{Hybrids-Paper-Statements:thm:rga-ouniv-not-decided+1-0}{%
\isakeywordONE{thm}\isamarkupfalse%
\ rga{\isacharunderscore}{\kern0pt}ouniv{\isacharunderscore}{\kern0pt}not{\isacharunderscore}{\kern0pt}decided%
\isanewline%
}%
\SNIP{Hybrids-Paper-Statements:thm:rga-ouniv-not-decided+1-1}{%
\isa{{\isasymexists}\isabound{x}{\isachardot}{\kern0pt}\ \isabound{x}\ {\isasymin}\ {\isacharminus}{\kern0pt}\ \isaconst{diagK}\ {\isasymand}\ {\isasymnot}\ {\isasymemptyset}\ {\isasymturnstile}\ \isactrlbold A\ \isactrlbold {\isasymcdot}\ \isaconst{ofam}\ \isabound{x}\ \isactrlbold B}%
}%
\SNIP{Hybrids-Paper-Statements:thm:rga-provable-omv+1-0}{%
\isakeywordONE{thm}\isamarkupfalse%
\ rga{\isacharunderscore}{\kern0pt}provable{\isacharunderscore}{\kern0pt}omv%
\isanewline%
}%
\SNIP{Hybrids-Paper-Statements:thm:rga-provable-omv+1-1}{%
\isa{{\isasymemptyset}\ {\isasymturnstile}\ \isavar{c}\ {\isasymLongrightarrow}\ \isaconst{omv}\ \isavar{c}\ {\isasymlbrace}\isaconst{True}{\isasymrbrace}}%
}%
\SNIP{Hybrids-Paper-Statements:thm:rga-sound+1-0}{%
\isakeywordONE{thm}\isamarkupfalse%
\ rga{\isacharunderscore}{\kern0pt}sound%
\isanewline%
}%
\SNIP{Hybrids-Paper-Statements:thm:rga-sound+1-1}{%
\isa{\isavar{{\isasymGamma}}\ {\isasymturnstile}\ \isavar{c}\ {\isasymLongrightarrow}\ \isaconst{rjt}\ \isavar{{\isasymGamma}}\ \isavar{c}}%
}%
\SNIP{Hybrids-Paper-Statements:thm:rga-stage-sound-closed-WWW+1-0}{%
\isakeywordONE{thm}\isamarkupfalse%
\ rga{\isacharunderscore}{\kern0pt}stage{\isacharunderscore}{\kern0pt}sound{\isacharunderscore}{\kern0pt}closed{\isacharunderscore}{\kern0pt}WWW%
\isanewline%
}%
\SNIP{Hybrids-Paper-Statements:thm:rga-stage-sound-closed-WWW+1-1}{%
\isa{{\isasymemptyset}\ {\isasymturnstile}\ \isavar{c}\ {\isasymLongrightarrow}\ {\isasymexists}\isabound{s}{\isachardot}{\kern0pt}\ \isaconst{veb{\isacharunderscore}{\kern0pt}valid}\ \isabound{s}\ {\isasymand}\ \isaconst{veb{\isacharunderscore}{\kern0pt}lt}\ \isabound{s}\ \isaconst{vWWW}\ {\isasymand}\ \isaconst{omvS}\ \isabound{s}\ \isavar{c}\ {\isasymlbrace}\isaconst{True}{\isasymrbrace}}%
}%
\SNIP{Hybrids-Paper-Statements:thm:rs-ne01+1-0}{%
\isakeywordONE{thm}\isamarkupfalse%
\ rs{\isacharunderscore}{\kern0pt}ne{\isadigit{0}}{\isadigit{1}}%
\isanewline%
}%
\SNIP{Hybrids-Paper-Statements:thm:rs-ne01+1-1}{%
\isa{\isavar{{\isasymGamma}}\ {\isasymturnstile}\ \isactrlbold {\isasymnot}\isactrlbold {\isadigit{0}}\ \isactrlbold {\isacharequal}{\kern0pt}\ \isactrlbold n\isaconst{Suc}\ {\isadigit{0}}}%
}%
\SNIP{Hybrids-Paper-Statements:thm:sgm-pg0-iff+1-0}{%
\isakeywordONE{thm}\isamarkupfalse%
\ sgm{\isacharunderscore}{\kern0pt}pg{\isadigit{0}}{\isacharunderscore}{\kern0pt}iff%
\isanewline%
}%
\SNIP{Hybrids-Paper-Statements:thm:sgm-pg0-iff+1-1}{%
\isa{{\isasymlbrakk}\isaconst{gsem}\ \isavar{S}{\isacharsemicolon}{\kern0pt}\ \isaconst{n{\isadigit{2}}pr}\ {\isacharparenleft}{\kern0pt}{\isasymlambda}\isabound{x}\ \isabound{y}{\isachardot}{\kern0pt}\ {\isasymlbrace}\isaconst{try{\isacharunderscore}{\kern0pt}rule}\ \isavar{S}\ \isabound{x}\ \isabound{y}{\isasymrbrace}{\isacharparenright}{\kern0pt}{\isasymrbrakk}\ {\isasymLongrightarrow}\ \isaconst{sgm{\isacharunderscore}{\kern0pt}pg{\isadigit{0}}}\ \isavar{S}\ {\isacharequal}{\kern0pt}\ {\isacharparenleft}{\kern0pt}{\isasymexists}\isabound{X{\isacharprime}{\kern0pt}}{\isachardot}{\kern0pt}\ \isaconst{gsem{\isacharunderscore}{\kern0pt}sound}\ \isavar{S}\ \isabound{X{\isacharprime}{\kern0pt}}{\isacharparenright}{\kern0pt}}%
}%
\SNIP{Hybrids-Paper-Statements:thm:sri-bad-conds+1-0}{%
\isakeywordONE{thm}\isamarkupfalse%
\ sri{\isacharunderscore}{\kern0pt}bad{\isacharunderscore}{\kern0pt}conds%
\isanewline%
}%
\SNIP{Hybrids-Paper-Statements:thm:sri-bad-conds+1-1}{%
\isa{\isavar{k}\ {\isasymin}\ {\isacharbraceleft}{\kern0pt}{\isadigit{1}}{\isadigit{0}}{\isacharbraceright}{\kern0pt}\ {\isasymLongrightarrow}\ {\isadigit{1}}{\isadigit{0}}\ {\isasymle}\ \isavar{k}\isasep\isanewline%
}%
\SNIP{Hybrids-Paper-Statements:thm:sri-bad-conds+1-2}{%
{\isasymlbrakk}\isavar{k}\ {\isasymin}\ {\isacharbraceleft}{\kern0pt}{\isadigit{1}}{\isadigit{0}}{\isacharbraceright}{\kern0pt}{\isacharsemicolon}{\kern0pt}\ \isaconst{length}\ \isavar{ts}\ {\isacharequal}{\kern0pt}\ {\isadigit{1}}{\isasymrbrakk}\ {\isasymLongrightarrow}\ \isavar{{\isasymsigma}}\ {\isasymdownharpoonleft}\ \isaconst{sri{\isacharunderscore}{\kern0pt}bad{\isacharunderscore}{\kern0pt}ante}\ \isavar{k}\ \isavar{ts}\ {\isacharequal}{\kern0pt}\ \isaconst{sri{\isacharunderscore}{\kern0pt}bad{\isacharunderscore}{\kern0pt}ante}\ \isavar{k}\ {\isacharparenleft}{\kern0pt}\isaconst{map}\ {\isacharparenleft}{\kern0pt}{\isacharparenleft}{\kern0pt}{\isasymdownharpoonleft}{\isacharparenright}{\kern0pt}\ \isavar{{\isasymsigma}}{\isacharparenright}{\kern0pt}\ \isavar{ts}{\isacharparenright}{\kern0pt}\isasep\isanewline%
}%
\SNIP{Hybrids-Paper-Statements:thm:sri-bad-conds+1-3}{%
{\isasymlbrakk}\isavar{k}\ {\isasymin}\ {\isacharbraceleft}{\kern0pt}{\isadigit{1}}{\isadigit{0}}{\isacharbraceright}{\kern0pt}{\isacharsemicolon}{\kern0pt}\ \isaconst{length}\ \isavar{ts}\ {\isacharequal}{\kern0pt}\ {\isadigit{1}}{\isacharsemicolon}{\kern0pt}\ {\isasymforall}\isabound{t}{\isasymin}\isaconst{set}\ \isavar{ts}{\isachardot}{\kern0pt}\ \isaconst{wftx}\ {\isacharbraceleft}{\kern0pt}{\isadigit{1}}{\isadigit{0}}{\isacharbraceright}{\kern0pt}\ \isabound{t}{\isasymrbrakk}\ {\isasymLongrightarrow}\ \isaconst{wftx}\ {\isacharbraceleft}{\kern0pt}{\isadigit{1}}{\isadigit{0}}{\isacharbraceright}{\kern0pt}\ {\isacharparenleft}{\kern0pt}\isaconst{sri{\isacharunderscore}{\kern0pt}bad{\isacharunderscore}{\kern0pt}ante}\ \isavar{k}\ \isavar{ts}{\isacharparenright}{\kern0pt}\isasep\isanewline%
}%
\SNIP{Hybrids-Paper-Statements:thm:sri-bad-conds+1-4}{%
{\isasymlbrakk}\isaconst{set}\ \isavar{P}\ {\isasymsubseteq}\ \isaconst{set}\ \isavar{P{\isacharprime}{\kern0pt}}{\isacharsemicolon}{\kern0pt}\ \isaconst{sri{\isacharunderscore}{\kern0pt}noX}\ \isavar{P}\ \isavar{{\isasymGamma}}\ \isavar{c}{\isasymrbrakk}\ {\isasymLongrightarrow}\ \isaconst{sri{\isacharunderscore}{\kern0pt}noX}\ \isavar{P{\isacharprime}{\kern0pt}}\ \isavar{{\isasymGamma}}\ \isavar{c}\isasep\isanewline%
}%
\SNIP{Hybrids-Paper-Statements:thm:sri-bad-conds+1-5}{%
\isaconst{sri{\isacharunderscore}{\kern0pt}noX}\ \isavar{P}\ \isavar{{\isasymGamma}}\ \isavar{c}\ {\isasymLongrightarrow}\ \isaconst{wftx}\ {\isacharbraceleft}{\kern0pt}{\isadigit{1}}{\isadigit{0}}{\isacharbraceright}{\kern0pt}\ \isavar{c}}%
}%
\SNIP{Hybrids-Paper-Statements:thm:tc-SC-proves-transfer+1-0}{%
\isakeywordONE{thm}\isamarkupfalse%
\ tc{\isacharunderscore}{\kern0pt}SC{\isacharunderscore}{\kern0pt}proves{\isacharunderscore}{\kern0pt}transfer%
\isanewline%
}%
\SNIP{Hybrids-Paper-Statements:thm:tc-SC-proves-transfer+1-1}{%
\isa{{\isasymlbrakk}\isaconst{PSati}\ {\isasymin}\ \isavar{gp}{\isacharsemicolon}{\kern0pt}\ \isaconst{PInf}\ {\isasymin}\ \isavar{gp}{\isacharsemicolon}{\kern0pt}\ \isaconst{PFound}\ {\isasymin}\ \isavar{gp}{\isacharsemicolon}{\kern0pt}\ \isaconst{prf{\isacharunderscore}{\kern0pt}derives{\isachardot}{\kern0pt}proves}\ {\isacharparenleft}{\kern0pt}\isaconst{gx{\isacharunderscore}{\kern0pt}zder}\ {\isacharparenleft}{\kern0pt}{\isasymlambda}{\isacharunderscore}{\kern0pt}{\isachardot}{\kern0pt}\ \isaconst{True}{\isacharparenright}{\kern0pt}\ {\isacharparenleft}{\kern0pt}{\isasymlambda}\isabound{c}{\isachardot}{\kern0pt}\ \isaconst{zf{\isacharunderscore}{\kern0pt}syntax{\isachardot}{\kern0pt}zf{\isacharunderscore}{\kern0pt}axiom}\ {\isasymlbrace}\isaconst{roNot}{\isasymrbrace}\ {\isasymlbrace}\isaconst{roOr}{\isasymrbrace}\ {\isasymlbrace}\isaconst{roEq}{\isasymrbrace}\ {\isadigit{1}}{\isadigit{0}}\ {\isadigit{1}}{\isadigit{1}}\ \isavar{wac}\ \isabound{c}\ {\isasymor}\ \isaconst{tcAx}\ \isabound{c}{\isacharparenright}{\kern0pt}{\isacharparenright}{\kern0pt}\ \isavar{P}\ {\isacharbraceleft}{\kern0pt}{\isacharbar}{\kern0pt}{\isacharbar}{\kern0pt}{\isacharbraceright}{\kern0pt}\ {\isacharparenleft}{\kern0pt}\isactrlbold {\isasymnot}\isactrlbold v\isactrlsub {\isadigit{0}}\ \isactrlbold {\isacharequal}{\kern0pt}\ \isactrlbold v\isactrlsub {\isadigit{0}}{\isacharparenright}{\kern0pt}{\isacharsemicolon}{\kern0pt}\ \isaconst{zf{\isacharunderscore}{\kern0pt}syntax{\isachardot}{\kern0pt}zz{\isacharunderscore}{\kern0pt}xwf{\isacharunderscore}{\kern0pt}prf}\ {\isasymlbrace}\isaconst{roNot}{\isasymrbrace}\ {\isasymlbrace}\isaconst{roOr}{\isasymrbrace}\ {\isasymlbrace}\isaconst{roEq}{\isasymrbrace}\ {\isadigit{1}}{\isadigit{0}}\ {\isadigit{1}}{\isadigit{1}}\ {\isacharbraceleft}{\kern0pt}{\isadigit{2}}{\isadigit{4}}{\isacharbraceright}{\kern0pt}\ {\isacharparenleft}{\kern0pt}{\isasymlambda}{\isacharunderscore}{\kern0pt}{\isachardot}{\kern0pt}\ {\isadigit{2}}{\isacharparenright}{\kern0pt}\ \isavar{P}{\isasymrbrakk}\ {\isasymLongrightarrow}\ {\isasymexists}\isabound{Q}{\isachardot}{\kern0pt}\ \isaconst{prf{\isacharunderscore}{\kern0pt}derives{\isachardot}{\kern0pt}proves}\ {\isacharparenleft}{\kern0pt}\isaconst{gzf{\isacharunderscore}{\kern0pt}derives}\ \isavar{gp}{\isacharparenright}{\kern0pt}\ \isabound{Q}\ {\isacharbraceleft}{\kern0pt}{\isacharbar}{\kern0pt}{\isacharbar}{\kern0pt}{\isacharbraceright}{\kern0pt}\ {\isacharparenleft}{\kern0pt}\isactrlbold {\isadigit{0}}\ \isactrlbold {\isacharequal}{\kern0pt}\ \isactrlbold {\isadigit{1}}{\isacharparenright}{\kern0pt}}%
}%
\SNIP{Hybrids-Paper-Statements:thm:tu-truth-proves-transfer+1-0}{%
\isakeywordONE{thm}\isamarkupfalse%
\ tu{\isacharunderscore}{\kern0pt}truth{\isacharunderscore}{\kern0pt}proves{\isacharunderscore}{\kern0pt}transfer%
\isanewline%
}%
\SNIP{Hybrids-Paper-Statements:thm:tu-truth-proves-transfer+1-1}{%
\isa{{\isasymlbrakk}\isaconst{PSati}\ {\isasymin}\ \isavar{gp}{\isacharsemicolon}{\kern0pt}\ \isaconst{PInf}\ {\isasymin}\ \isavar{gp}{\isacharsemicolon}{\kern0pt}\ \isaconst{PFound}\ {\isasymin}\ \isavar{gp}{\isacharsemicolon}{\kern0pt}\ \isaconst{prf{\isacharunderscore}{\kern0pt}derives{\isachardot}{\kern0pt}proves}\ {\isacharparenleft}{\kern0pt}\isaconst{gx{\isacharunderscore}{\kern0pt}zder}\ {\isacharparenleft}{\kern0pt}{\isasymlambda}{\isacharunderscore}{\kern0pt}{\isachardot}{\kern0pt}\ \isaconst{True}{\isacharparenright}{\kern0pt}\ {\isacharparenleft}{\kern0pt}{\isasymlambda}\isabound{c}{\isachardot}{\kern0pt}\ \isaconst{zf{\isacharunderscore}{\kern0pt}syntax{\isachardot}{\kern0pt}zf{\isacharunderscore}{\kern0pt}axiom}\ {\isasymlbrace}\isaconst{roNot}{\isasymrbrace}\ {\isasymlbrace}\isaconst{roOr}{\isasymrbrace}\ {\isasymlbrace}\isaconst{roEq}{\isasymrbrace}\ {\isadigit{1}}{\isadigit{0}}\ {\isadigit{1}}{\isadigit{1}}\ \isavar{wac}\ \isabound{c}\ {\isasymor}\ \isaconst{tuAx}\ \isabound{c}{\isacharparenright}{\kern0pt}{\isacharparenright}{\kern0pt}\ \isavar{P}\ {\isacharbraceleft}{\kern0pt}{\isacharbar}{\kern0pt}{\isacharbar}{\kern0pt}{\isacharbraceright}{\kern0pt}\ {\isacharparenleft}{\kern0pt}\isactrlbold {\isasymnot}\isactrlbold v\isactrlsub {\isadigit{0}}\ \isactrlbold {\isacharequal}{\kern0pt}\ \isactrlbold v\isactrlsub {\isadigit{0}}{\isacharparenright}{\kern0pt}{\isacharsemicolon}{\kern0pt}\ \isaconst{zf{\isacharunderscore}{\kern0pt}syntax{\isachardot}{\kern0pt}zz{\isacharunderscore}{\kern0pt}xwf{\isacharunderscore}{\kern0pt}prf}\ {\isasymlbrace}\isaconst{roNot}{\isasymrbrace}\ {\isasymlbrace}\isaconst{roOr}{\isasymrbrace}\ {\isasymlbrace}\isaconst{roEq}{\isasymrbrace}\ {\isadigit{1}}{\isadigit{0}}\ {\isadigit{1}}{\isadigit{1}}\ {\isacharbraceleft}{\kern0pt}{\isadigit{2}}{\isadigit{5}}{\isacharbraceright}{\kern0pt}\ {\isacharparenleft}{\kern0pt}{\isasymlambda}{\isacharunderscore}{\kern0pt}{\isachardot}{\kern0pt}\ {\isadigit{1}}{\isacharparenright}{\kern0pt}\ \isavar{P}{\isasymrbrakk}\ {\isasymLongrightarrow}\ {\isasymexists}\isabound{Q}{\isachardot}{\kern0pt}\ \isaconst{prf{\isacharunderscore}{\kern0pt}derives{\isachardot}{\kern0pt}proves}\ {\isacharparenleft}{\kern0pt}\isaconst{gzf{\isacharunderscore}{\kern0pt}derives}\ \isavar{gp}{\isacharparenright}{\kern0pt}\ \isabound{Q}\ {\isacharbraceleft}{\kern0pt}{\isacharbar}{\kern0pt}{\isacharbar}{\kern0pt}{\isacharbraceright}{\kern0pt}\ {\isacharparenleft}{\kern0pt}\isactrlbold {\isadigit{0}}\ \isactrlbold {\isacharequal}{\kern0pt}\ \isactrlbold {\isadigit{1}}{\isacharparenright}{\kern0pt}}%
}%
\SNIP{Hybrids-Paper-Statements:thm:wfc-finsertI+1-0}{%
\isakeywordONE{thm}\isamarkupfalse%
\ wfc{\isacharunderscore}{\kern0pt}finsertI%
\isanewline%
}%
\SNIP{Hybrids-Paper-Statements:thm:wfc-finsertI+1-1}{%
\isa{{\isasymlbrakk}\isaconst{wft}\ \isavar{a}{\isacharsemicolon}{\kern0pt}\ \isaconst{wfc}\ \isavar{{\isasymGamma}}{\isasymrbrakk}\ {\isasymLongrightarrow}\ \isaconst{wfc}\ {\isacharparenleft}{\kern0pt}\isavar{a}\ {\isasymtriangleright}\ \isavar{{\isasymGamma}}{\isacharparenright}{\kern0pt}}%
}%
\SNIP{Hybrids-Paper-Statements:thm:zsx-gdec+1-0}{%
\isakeywordONE{thm}\isamarkupfalse%
\ zsx{\isacharunderscore}{\kern0pt}gdec%
\isanewline%
}%
\SNIP{Hybrids-Paper-Statements:thm:zsx-gdec+1-1}{%
\isa{\isavar{{\isasymGamma}}\ {\isasymturnstile}\ \isavar{c}\ \isactrlbold N\ {\isasymLongrightarrow}\ \isavar{{\isasymGamma}}\ {\isasymturnstile}\ \isaconst{zsx{\isacharunderscore}{\kern0pt}gNeg}\ \isavar{c}\ \isactrlbold B\isasep\isanewline%
}%
\SNIP{Hybrids-Paper-Statements:thm:zsx-gdec+1-2}{%
\isavar{{\isasymGamma}}\ {\isasymturnstile}\ \isavar{c}\ \isactrlbold N\ {\isasymLongrightarrow}\ \isavar{{\isasymGamma}}\ {\isasymturnstile}\ \isaconst{zsx{\isacharunderscore}{\kern0pt}gOr}\ \isavar{c}\ \isactrlbold B\isasep\isanewline%
}%
\SNIP{Hybrids-Paper-Statements:thm:zsx-gdec+1-3}{%
\isavar{{\isasymGamma}}\ {\isasymturnstile}\ \isavar{c}\ \isactrlbold N\ {\isasymLongrightarrow}\ \isavar{{\isasymGamma}}\ {\isasymturnstile}\ \isaconst{zsx{\isacharunderscore}{\kern0pt}gAll}\ \isavar{c}\ \isactrlbold B\isasep\isanewline%
}%
\SNIP{Hybrids-Paper-Statements:thm:zsx-gdec+1-4}{%
\isavar{{\isasymGamma}}\ {\isasymturnstile}\ \isavar{c}\ \isactrlbold N\ {\isasymLongrightarrow}\ \isavar{{\isasymGamma}}\ {\isasymturnstile}\ \isaconst{zsx{\isacharunderscore}{\kern0pt}gAt}\ \isavar{c}\ \isactrlbold B}%
}%
\SNIP{Hybrids-Paper-Statements:thm:zsx-lt-Neg+1-0}{%
\isakeywordONE{thm}\isamarkupfalse%
\ zsx{\isacharunderscore}{\kern0pt}lt{\isacharunderscore}{\kern0pt}Neg%
\isanewline%
}%
\SNIP{Hybrids-Paper-Statements:thm:zsx-lt-Neg+1-1}{%
\isa{{\isasymlbrakk}\isavar{{\isasymGamma}}\ {\isasymturnstile}\ \isavar{c}\ \isactrlbold N{\isacharsemicolon}{\kern0pt}\ \isavar{{\isasymGamma}}\ {\isasymturnstile}\ \isaconst{zsx{\isacharunderscore}{\kern0pt}gNeg}\ \isavar{c}{\isasymrbrakk}\ {\isasymLongrightarrow}\ \isavar{{\isasymGamma}}\ {\isasymturnstile}\ \isaconst{gapSub}\ {\isacharparenleft}{\kern0pt}\isactrlbold S\ \isaconst{zsx{\isacharunderscore}{\kern0pt}k{\isadigit{1}}}\ \isavar{c}{\isacharparenright}{\kern0pt}\ \isavar{c}\ \isactrlbold {\isacharequal}{\kern0pt}\ \isactrlbold {\isadigit{0}}}%
}%
\SNIP{Hybrids-Paper-Statements:thm:zsx-lt-Or1+1-0}{%
\isakeywordONE{thm}\isamarkupfalse%
\ zsx{\isacharunderscore}{\kern0pt}lt{\isacharunderscore}{\kern0pt}Or{\isadigit{1}}%
\isanewline%
}%
\SNIP{Hybrids-Paper-Statements:thm:zsx-lt-Or1+1-1}{%
\isa{{\isasymlbrakk}\isavar{{\isasymGamma}}\ {\isasymturnstile}\ \isavar{c}\ \isactrlbold N{\isacharsemicolon}{\kern0pt}\ \isavar{{\isasymGamma}}\ {\isasymturnstile}\ \isaconst{zsx{\isacharunderscore}{\kern0pt}gOr}\ \isavar{c}{\isasymrbrakk}\ {\isasymLongrightarrow}\ \isavar{{\isasymGamma}}\ {\isasymturnstile}\ \isaconst{gapSub}\ {\isacharparenleft}{\kern0pt}\isactrlbold S\ \isaconst{zsx{\isacharunderscore}{\kern0pt}k{\isadigit{1}}}\ \isavar{c}{\isacharparenright}{\kern0pt}\ \isavar{c}\ \isactrlbold {\isacharequal}{\kern0pt}\ \isactrlbold {\isadigit{0}}}%
}%
\SNIP{Hybrids-Paper-Statements:thm:zsx-lt-Or2+1-0}{%
\isakeywordONE{thm}\isamarkupfalse%
\ zsx{\isacharunderscore}{\kern0pt}lt{\isacharunderscore}{\kern0pt}Or{\isadigit{2}}%
\isanewline%
}%
\SNIP{Hybrids-Paper-Statements:thm:zsx-lt-Or2+1-1}{%
\isa{{\isasymlbrakk}\isavar{{\isasymGamma}}\ {\isasymturnstile}\ \isavar{c}\ \isactrlbold N{\isacharsemicolon}{\kern0pt}\ \isavar{{\isasymGamma}}\ {\isasymturnstile}\ \isaconst{zsx{\isacharunderscore}{\kern0pt}gOr}\ \isavar{c}{\isasymrbrakk}\ {\isasymLongrightarrow}\ \isavar{{\isasymGamma}}\ {\isasymturnstile}\ \isaconst{gapSub}\ {\isacharparenleft}{\kern0pt}\isactrlbold S\ \isaconst{zsx{\isacharunderscore}{\kern0pt}k{\isadigit{2}}}\ \isavar{c}{\isacharparenright}{\kern0pt}\ \isavar{c}\ \isactrlbold {\isacharequal}{\kern0pt}\ \isactrlbold {\isadigit{0}}}%
}%
\SNIP{Hybrids-Paper-Statements:thm:zsx-num-All+1-0}{%
\isakeywordONE{thm}\isamarkupfalse%
\ zsx{\isacharunderscore}{\kern0pt}num{\isacharunderscore}{\kern0pt}All%
\isanewline%
}%
\SNIP{Hybrids-Paper-Statements:thm:zsx-num-All+1-1}{%
\isa{\isavar{{\isasymGamma}}\ {\isasymturnstile}\ \isactrlbold n{\isasymlbrace}\isaconst{trm{\isacharunderscore}{\kern0pt}all{\isacharunderscore}{\kern0pt}prim{\isachardot}{\kern0pt}trmAll}\ {\isadigit{1}}{\isadigit{1}}\ \isavar{a}{\isasymrbrace}\ \isactrlbold {\isacharequal}{\kern0pt}\ \isaconst{zsx{\isacharunderscore}{\kern0pt}mkAll}\ {\isacharparenleft}{\kern0pt}\isactrlbold n{\isasymlbrace}\isavar{a}{\isasymrbrace}{\isacharparenright}{\kern0pt}}%
}%
\SNIP{Hybrids-Paper-Statements:thm:zsx-num-In+1-0}{%
\isakeywordONE{thm}\isamarkupfalse%
\ zsx{\isacharunderscore}{\kern0pt}num{\isacharunderscore}{\kern0pt}In%
\isanewline%
}%
\SNIP{Hybrids-Paper-Statements:thm:zsx-num-In+1-1}{%
\isa{\isavar{{\isasymGamma}}\ {\isasymturnstile}\ \isactrlbold n{\isasymlbrace}\isaconst{trm{\isacharunderscore}{\kern0pt}rel{\isadigit{2}}{\isacharunderscore}{\kern0pt}prim{\isachardot}{\kern0pt}trmRel}\ {\isadigit{1}}{\isadigit{0}}\ {\isacharparenleft}{\kern0pt}\isaconst{trmVar}\ \isavar{p}{\isacharparenright}{\kern0pt}\ {\isacharparenleft}{\kern0pt}\isaconst{trmVar}\ \isavar{q}{\isacharparenright}{\kern0pt}{\isasymrbrace}\ \isactrlbold {\isacharequal}{\kern0pt}\ \isaconst{zsx{\isacharunderscore}{\kern0pt}mkIn}\ {\isacharparenleft}{\kern0pt}\isaconst{zsx{\isacharunderscore}{\kern0pt}vc}\ {\isacharparenleft}{\kern0pt}\isactrlbold n\isavar{p}{\isacharparenright}{\kern0pt}{\isacharparenright}{\kern0pt}\ {\isacharparenleft}{\kern0pt}\isaconst{zsx{\isacharunderscore}{\kern0pt}vc}\ {\isacharparenleft}{\kern0pt}\isactrlbold n\isavar{q}{\isacharparenright}{\kern0pt}{\isacharparenright}{\kern0pt}}%
}%
\SNIP{Hybrids-Paper-Statements:thm:zsx-num-Neg+1-0}{%
\isakeywordONE{thm}\isamarkupfalse%
\ zsx{\isacharunderscore}{\kern0pt}num{\isacharunderscore}{\kern0pt}Neg%
\isanewline%
}%
\SNIP{Hybrids-Paper-Statements:thm:zsx-num-Neg+1-1}{%
\isa{\isavar{{\isasymGamma}}\ {\isasymturnstile}\ \isactrlbold n{\isasymlbrace}\isactrlbold {\isasymnot}\isavar{a}{\isasymrbrace}\ \isactrlbold {\isacharequal}{\kern0pt}\ \isaconst{mkNegS}\ {\isacharparenleft}{\kern0pt}\isactrlbold n{\isasymlbrace}\isavar{a}{\isasymrbrace}{\isacharparenright}{\kern0pt}}%
}%
\SNIP{Hybrids-Paper-Statements:thm:ir-allE+8-0}{%
\isakeywordONE{thm}\isamarkupfalse%
\ ir{\isacharunderscore}{\kern0pt}allE%
\isanewline%
}%
\SNIP{Hybrids-Paper-Statements:thm:ir-allE+8-1}{%
\isa{{\isasymlbrakk}\isavar{{\isasymGamma}}\ {\isasymturnstile}\ \isactrlbold A\ \isactrlbold {\isasymcdot}\ \isavar{f}{\isacharsemicolon}{\kern0pt}\ \isavar{{\isasymGamma}}\ {\isasymturnstile}\ \isavar{a}\ \isactrlbold N{\isasymrbrakk}\ {\isasymLongrightarrow}\ \isavar{{\isasymGamma}}\ {\isasymturnstile}\ \isavar{f}\ \isactrlbold {\isasymcdot}\ \isavar{a}}%
}%
\SNIP{Hybrids-Paper-Statements:thm:ir-allI+8-0}{%
\isakeywordONE{thm}\isamarkupfalse%
\ ir{\isacharunderscore}{\kern0pt}allI%
\isanewline%
}%
\SNIP{Hybrids-Paper-Statements:thm:ir-allI+8-1}{%
\isa{\isactrlbold v\isactrlsub {\isadigit{0}}\ \isactrlbold N\ {\isasymtriangleright}\ {\isasymupharpoonleft}\isavar{{\isasymGamma}}\ {\isasymturnstile}\ {\isacharparenleft}{\kern0pt}{\isasymupharpoonleft}\isavar{f}{\isacharparenright}{\kern0pt}\ \isactrlbold {\isasymcdot}\ \isactrlbold v\isactrlsub {\isadigit{0}}\ {\isasymLongrightarrow}\ \isavar{{\isasymGamma}}\ {\isasymturnstile}\ \isactrlbold A\ \isactrlbold {\isasymcdot}\ \isavar{f}}%
}%
\SNIP{Hybrids-Paper-Statements:thm:ir-allI-open+5-0}{%
\isakeywordONE{thm}\isamarkupfalse%
\ ir{\isacharunderscore}{\kern0pt}allI{\isacharunderscore}{\kern0pt}open%
\isanewline%
}%
\SNIP{Hybrids-Paper-Statements:thm:ir-allI-open+5-1}{%
\isa{\isactrlbold v\isactrlsub {\isadigit{0}}\ \isactrlbold N\ {\isasymtriangleright}\ {\isasymupharpoonleft}\isavar{{\isasymGamma}}\ {\isasymturnstile}\ \isavar{c}\ {\isasymLongrightarrow}\ \isavar{{\isasymGamma}}\ {\isasymturnstile}\ \isactrlbold A\ \isactrlbold {\isasymcdot}\ {\isacharparenleft}{\kern0pt}\isactrlbold {\isasymlambda}\isavar{c}{\isacharparenright}{\kern0pt}}%
}%
\SNIP{Hybrids-Paper-Statements:thm:ir-boolI+4-0}{%
\isakeywordONE{thm}\isamarkupfalse%
\ ir{\isacharunderscore}{\kern0pt}boolI%
\isanewline%
}%
\SNIP{Hybrids-Paper-Statements:thm:ir-boolI+4-1}{%
\isa{\isavar{{\isasymGamma}}\ {\isasymturnstile}\ \isavar{a}\ \isactrlbold {\isasymor}\ \isactrlbold {\isasymnot}\isavar{a}\ {\isasymLongrightarrow}\ \isavar{{\isasymGamma}}\ {\isasymturnstile}\ \isavar{a}\ \isactrlbold B}%
}%
\SNIP{Hybrids-Paper-Statements:thm:ir-conv+5-0}{%
\isakeywordONE{thm}\isamarkupfalse%
\ ir{\isacharunderscore}{\kern0pt}conv%
\isanewline%
}%
\SNIP{Hybrids-Paper-Statements:thm:ir-conv+5-1}{%
\isa{{\isasymlbrakk}\isavar{{\isasymGamma}}\ {\isasymturnstile}\ \isavar{c{\isacharprime}{\kern0pt}}{\isacharsemicolon}{\kern0pt}\ \isaconst{hstep}\ \isavar{c}\ \isavar{c{\isacharprime}{\kern0pt}}{\isasymrbrakk}\ {\isasymLongrightarrow}\ \isavar{{\isasymGamma}}\ {\isasymturnstile}\ \isavar{c}}%
}%
\SNIP{Hybrids-Paper-Statements:thm:ir-convE+5-0}{%
\isakeywordONE{thm}\isamarkupfalse%
\ ir{\isacharunderscore}{\kern0pt}convE%
\isanewline%
}%
\SNIP{Hybrids-Paper-Statements:thm:ir-convE+5-1}{%
\isa{{\isasymlbrakk}\isavar{{\isasymGamma}}\ {\isasymturnstile}\ \isavar{c}{\isacharsemicolon}{\kern0pt}\ \isaconst{hstep}\ \isavar{c}\ \isavar{c{\isacharprime}{\kern0pt}}{\isasymrbrakk}\ {\isasymLongrightarrow}\ \isavar{{\isasymGamma}}\ {\isasymturnstile}\ \isavar{c{\isacharprime}{\kern0pt}}}%
}%
\SNIP{Hybrids-Paper-Statements:thm:ir-conv-neg+4-0}{%
\isakeywordONE{thm}\isamarkupfalse%
\ ir{\isacharunderscore}{\kern0pt}conv{\isacharunderscore}{\kern0pt}neg%
\isanewline%
}%
\SNIP{Hybrids-Paper-Statements:thm:ir-conv-neg+4-1}{%
\isa{{\isasymlbrakk}\isavar{{\isasymGamma}}\ {\isasymturnstile}\ \isactrlbold {\isasymnot}\isavar{c{\isacharprime}{\kern0pt}}{\isacharsemicolon}{\kern0pt}\ \isaconst{hstep}\ \isavar{c}\ \isavar{c{\isacharprime}{\kern0pt}}{\isasymrbrakk}\ {\isasymLongrightarrow}\ \isavar{{\isasymGamma}}\ {\isasymturnstile}\ \isactrlbold {\isasymnot}\isavar{c}}%
}%
\SNIP{Hybrids-Paper-Statements:thm:ir-conv-negE+4-0}{%
\isakeywordONE{thm}\isamarkupfalse%
\ ir{\isacharunderscore}{\kern0pt}conv{\isacharunderscore}{\kern0pt}negE%
\isanewline%
}%
\SNIP{Hybrids-Paper-Statements:thm:ir-conv-negE+4-1}{%
\isa{{\isasymlbrakk}\isavar{{\isasymGamma}}\ {\isasymturnstile}\ \isactrlbold {\isasymnot}\isavar{c}{\isacharsemicolon}{\kern0pt}\ \isaconst{hstep}\ \isavar{c}\ \isavar{c{\isacharprime}{\kern0pt}}{\isasymrbrakk}\ {\isasymLongrightarrow}\ \isavar{{\isasymGamma}}\ {\isasymturnstile}\ \isactrlbold {\isasymnot}\isavar{c{\isacharprime}{\kern0pt}}}%
}%
\SNIP{Hybrids-Paper-Statements:thm:ir-cut+6-0}{%
\isakeywordONE{thm}\isamarkupfalse%
\ ir{\isacharunderscore}{\kern0pt}cut%
\isanewline%
}%
\SNIP{Hybrids-Paper-Statements:thm:ir-cut+6-1}{%
\isa{{\isasymlbrakk}\isavar{{\isasymGamma}}\ {\isasymturnstile}\ \isavar{a}{\isacharsemicolon}{\kern0pt}\ \isavar{a}\ {\isasymtriangleright}\ \isavar{{\isasymGamma}}\ {\isasymturnstile}\ \isavar{c}{\isasymrbrakk}\ {\isasymLongrightarrow}\ \isavar{{\isasymGamma}}\ {\isasymturnstile}\ \isavar{c}}%
}%
\SNIP{Hybrids-Paper-Statements:thm:ir-disjE1+6-0}{%
\isakeywordONE{thm}\isamarkupfalse%
\ ir{\isacharunderscore}{\kern0pt}disjE{\isadigit{1}}%
\isanewline%
}%
\SNIP{Hybrids-Paper-Statements:thm:ir-disjE1+6-1}{%
\isa{{\isasymlbrakk}\isavar{{\isasymGamma}}\ {\isasymturnstile}\ \isavar{a}\ \isactrlbold {\isasymor}\ \isavar{b}{\isacharsemicolon}{\kern0pt}\ \isavar{a}\ {\isasymtriangleright}\ \isavar{{\isasymGamma}}\ {\isasymturnstile}\ \isavar{c}{\isacharsemicolon}{\kern0pt}\ \isavar{b}\ {\isasymtriangleright}\ \isavar{{\isasymGamma}}\ {\isasymturnstile}\ \isavar{c}{\isasymrbrakk}\ {\isasymLongrightarrow}\ \isavar{{\isasymGamma}}\ {\isasymturnstile}\ \isavar{c}}%
}%
\SNIP{Hybrids-Paper-Statements:thm:ir-disjE2+6-0}{%
\isakeywordONE{thm}\isamarkupfalse%
\ ir{\isacharunderscore}{\kern0pt}disjE{\isadigit{2}}%
\isanewline%
}%
\SNIP{Hybrids-Paper-Statements:thm:ir-disjE2+6-1}{%
\isa{\isavar{{\isasymGamma}}\ {\isasymturnstile}\ \isactrlbold {\isasymnot}{\isacharparenleft}{\kern0pt}\isavar{a}\ \isactrlbold {\isasymor}\ \isavar{b}{\isacharparenright}{\kern0pt}\ {\isasymLongrightarrow}\ \isavar{{\isasymGamma}}\ {\isasymturnstile}\ \isactrlbold {\isasymnot}\isavar{a}}%
}%
\SNIP{Hybrids-Paper-Statements:thm:ir-disjE3+6-0}{%
\isakeywordONE{thm}\isamarkupfalse%
\ ir{\isacharunderscore}{\kern0pt}disjE{\isadigit{3}}%
\isanewline%
}%
\SNIP{Hybrids-Paper-Statements:thm:ir-disjE3+6-1}{%
\isa{\isavar{{\isasymGamma}}\ {\isasymturnstile}\ \isactrlbold {\isasymnot}{\isacharparenleft}{\kern0pt}\isavar{a}\ \isactrlbold {\isasymor}\ \isavar{b}{\isacharparenright}{\kern0pt}\ {\isasymLongrightarrow}\ \isavar{{\isasymGamma}}\ {\isasymturnstile}\ \isactrlbold {\isasymnot}\isavar{b}}%
}%
\SNIP{Hybrids-Paper-Statements:thm:ir-disjI1+7-0}{%
\isakeywordONE{thm}\isamarkupfalse%
\ ir{\isacharunderscore}{\kern0pt}disjI{\isadigit{1}}%
\isanewline%
}%
\SNIP{Hybrids-Paper-Statements:thm:ir-disjI1+7-1}{%
\isa{{\isasymlbrakk}\isavar{{\isasymGamma}}\ {\isasymturnstile}\ \isavar{a}{\isacharsemicolon}{\kern0pt}\ \isaconst{wft}\ \isavar{b}{\isasymrbrakk}\ {\isasymLongrightarrow}\ \isavar{{\isasymGamma}}\ {\isasymturnstile}\ \isavar{a}\ \isactrlbold {\isasymor}\ \isavar{b}}%
}%
\SNIP{Hybrids-Paper-Statements:thm:ir-disjI2+7-0}{%
\isakeywordONE{thm}\isamarkupfalse%
\ ir{\isacharunderscore}{\kern0pt}disjI{\isadigit{2}}%
\isanewline%
}%
\SNIP{Hybrids-Paper-Statements:thm:ir-disjI2+7-1}{%
\isa{{\isasymlbrakk}\isavar{{\isasymGamma}}\ {\isasymturnstile}\ \isavar{b}{\isacharsemicolon}{\kern0pt}\ \isaconst{wft}\ \isavar{a}{\isasymrbrakk}\ {\isasymLongrightarrow}\ \isavar{{\isasymGamma}}\ {\isasymturnstile}\ \isavar{a}\ \isactrlbold {\isasymor}\ \isavar{b}}%
}%
\SNIP{Hybrids-Paper-Statements:thm:ir-disjI3+6-0}{%
\isakeywordONE{thm}\isamarkupfalse%
\ ir{\isacharunderscore}{\kern0pt}disjI{\isadigit{3}}%
\isanewline%
}%
\SNIP{Hybrids-Paper-Statements:thm:ir-disjI3+6-1}{%
\isa{{\isasymlbrakk}\isavar{{\isasymGamma}}\ {\isasymturnstile}\ \isactrlbold {\isasymnot}\isavar{a}{\isacharsemicolon}{\kern0pt}\ \isavar{{\isasymGamma}}\ {\isasymturnstile}\ \isactrlbold {\isasymnot}\isavar{b}{\isasymrbrakk}\ {\isasymLongrightarrow}\ \isavar{{\isasymGamma}}\ {\isasymturnstile}\ \isactrlbold {\isasymnot}{\isacharparenleft}{\kern0pt}\isavar{a}\ \isactrlbold {\isasymor}\ \isavar{b}{\isacharparenright}{\kern0pt}}%
}%
\SNIP{Hybrids-Paper-Statements:thm:ir-dnegE+6-0}{%
\isakeywordONE{thm}\isamarkupfalse%
\ ir{\isacharunderscore}{\kern0pt}dnegE%
\isanewline%
}%
\SNIP{Hybrids-Paper-Statements:thm:ir-dnegE+6-1}{%
\isa{\isavar{{\isasymGamma}}\ {\isasymturnstile}\ \isactrlbold {\isasymnot}\isactrlbold {\isasymnot}\isavar{a}\ {\isasymLongrightarrow}\ \isavar{{\isasymGamma}}\ {\isasymturnstile}\ \isavar{a}}%
}%
\SNIP{Hybrids-Paper-Statements:thm:ir-dnegI+6-0}{%
\isakeywordONE{thm}\isamarkupfalse%
\ ir{\isacharunderscore}{\kern0pt}dnegI%
\isanewline%
}%
\SNIP{Hybrids-Paper-Statements:thm:ir-dnegI+6-1}{%
\isa{\isavar{{\isasymGamma}}\ {\isasymturnstile}\ \isavar{a}\ {\isasymLongrightarrow}\ \isavar{{\isasymGamma}}\ {\isasymturnstile}\ \isactrlbold {\isasymnot}\isactrlbold {\isasymnot}\isavar{a}}%
}%
\SNIP{Hybrids-Paper-Statements:thm:ir-eqTI+5-0}{%
\isakeywordONE{thm}\isamarkupfalse%
\ ir{\isacharunderscore}{\kern0pt}eqTI%
\isanewline%
}%
\SNIP{Hybrids-Paper-Statements:thm:ir-eqTI+5-1}{%
\isa{{\isasymlbrakk}\isavar{{\isasymGamma}}\ {\isasymturnstile}\ \isavar{a}\ \isactrlbold N{\isacharsemicolon}{\kern0pt}\ \isavar{{\isasymGamma}}\ {\isasymturnstile}\ \isavar{b}\ \isactrlbold N{\isasymrbrakk}\ {\isasymLongrightarrow}\ \isavar{{\isasymGamma}}\ {\isasymturnstile}\ \isavar{a}\ \isactrlbold {\isacharequal}{\kern0pt}\ \isavar{b}\ \isactrlbold B}%
}%
\SNIP{Hybrids-Paper-Statements:thm:ir-hyp+6-0}{%
\isakeywordONE{thm}\isamarkupfalse%
\ ir{\isacharunderscore}{\kern0pt}hyp%
\isanewline%
}%
\SNIP{Hybrids-Paper-Statements:thm:ir-hyp+6-1}{%
\isa{\isaconst{wft}\ \isavar{c}\ {\isasymLongrightarrow}\ \isavar{c}\ {\isasymtriangleright}\ \isavar{{\isasymGamma}}\ {\isasymturnstile}\ \isavar{c}}%
}%
\SNIP{Hybrids-Paper-Statements:thm:ir-impI-bool+4-0}{%
\isakeywordONE{thm}\isamarkupfalse%
\ ir{\isacharunderscore}{\kern0pt}impI{\isacharunderscore}{\kern0pt}bool%
\isanewline%
}%
\SNIP{Hybrids-Paper-Statements:thm:ir-impI-bool+4-1}{%
\isa{{\isasymlbrakk}\isavar{{\isasymGamma}}\ {\isasymturnstile}\ \isavar{a}\ \isactrlbold B{\isacharsemicolon}{\kern0pt}\ \isavar{a}\ {\isasymtriangleright}\ \isavar{{\isasymGamma}}\ {\isasymturnstile}\ \isavar{c}{\isasymrbrakk}\ {\isasymLongrightarrow}\ \isavar{{\isasymGamma}}\ {\isasymturnstile}\ \isavar{a}\ \isactrlbold {\isasymlongrightarrow}\ \isavar{c}}%
}%
\SNIP{Hybrids-Paper-Statements:thm:ir-impTI+5-0}{%
\isakeywordONE{thm}\isamarkupfalse%
\ ir{\isacharunderscore}{\kern0pt}impTI%
\isanewline%
}%
\SNIP{Hybrids-Paper-Statements:thm:ir-impTI+5-1}{%
\isa{{\isasymlbrakk}\isavar{{\isasymGamma}}\ {\isasymturnstile}\ \isavar{a}\ \isactrlbold B{\isacharsemicolon}{\kern0pt}\ \isavar{{\isasymGamma}}\ {\isasymturnstile}\ \isavar{b}\ \isactrlbold B{\isasymrbrakk}\ {\isasymLongrightarrow}\ \isavar{{\isasymGamma}}\ {\isasymturnstile}\ \isavar{a}\ \isactrlbold {\isasymlongrightarrow}\ \isavar{b}\ \isactrlbold B}%
}%
\SNIP{Hybrids-Paper-Statements:thm:ir-mp+4-0}{%
\isakeywordONE{thm}\isamarkupfalse%
\ ir{\isacharunderscore}{\kern0pt}mp%
\isanewline%
}%
\SNIP{Hybrids-Paper-Statements:thm:ir-mp+4-1}{%
\isa{{\isasymlbrakk}\isavar{{\isasymGamma}}\ {\isasymturnstile}\ \isavar{a}\ \isactrlbold {\isasymlongrightarrow}\ \isavar{c}{\isacharsemicolon}{\kern0pt}\ \isavar{{\isasymGamma}}\ {\isasymturnstile}\ \isavar{a}{\isacharsemicolon}{\kern0pt}\ \isaconst{wft}\ \isavar{c}{\isasymrbrakk}\ {\isasymLongrightarrow}\ \isavar{{\isasymGamma}}\ {\isasymturnstile}\ \isavar{c}}%
}%
\SNIP{Hybrids-Paper-Statements:thm:ir-negE+7-0}{%
\isakeywordONE{thm}\isamarkupfalse%
\ ir{\isacharunderscore}{\kern0pt}negE%
\isanewline%
}%
\SNIP{Hybrids-Paper-Statements:thm:ir-negE+7-1}{%
\isa{{\isasymlbrakk}\isavar{{\isasymGamma}}\ {\isasymturnstile}\ \isactrlbold {\isasymnot}\isavar{a}{\isacharsemicolon}{\kern0pt}\ \isavar{{\isasymGamma}}\ {\isasymturnstile}\ \isavar{a}{\isacharsemicolon}{\kern0pt}\ \isaconst{wft}\ \isavar{c}{\isasymrbrakk}\ {\isasymLongrightarrow}\ \isavar{{\isasymGamma}}\ {\isasymturnstile}\ \isavar{c}}%
}%
\SNIP{Hybrids-Paper-Statements:thm:ir-negTI+5-0}{%
\isakeywordONE{thm}\isamarkupfalse%
\ ir{\isacharunderscore}{\kern0pt}negTI%
\isanewline%
}%
\SNIP{Hybrids-Paper-Statements:thm:ir-negTI+5-1}{%
\isa{\isavar{{\isasymGamma}}\ {\isasymturnstile}\ \isavar{a}\ \isactrlbold B\ {\isasymLongrightarrow}\ \isavar{{\isasymGamma}}\ {\isasymturnstile}\ \isactrlbold {\isasymnot}\isavar{a}\ \isactrlbold B}%
}%
\SNIP{Hybrids-Paper-Statements:thm:ir-not-allE+5-0}{%
\isakeywordONE{thm}\isamarkupfalse%
\ ir{\isacharunderscore}{\kern0pt}not{\isacharunderscore}{\kern0pt}allE%
\isanewline%
}%
\SNIP{Hybrids-Paper-Statements:thm:ir-not-allE+5-1}{%
\isa{{\isasymlbrakk}\isavar{{\isasymGamma}}\ {\isasymturnstile}\ \isactrlbold {\isasymnot}\isactrlbold A\ \isactrlbold {\isasymcdot}\ \isavar{f}{\isacharsemicolon}{\kern0pt}\ \isactrlbold v\isactrlsub {\isadigit{0}}\ \isactrlbold N\ {\isasymtriangleright}\ \isactrlbold {\isasymnot}{\isacharparenleft}{\kern0pt}{\isasymupharpoonleft}\isavar{f}{\isacharparenright}{\kern0pt}\ \isactrlbold {\isasymcdot}\ \isactrlbold v\isactrlsub {\isadigit{0}}\ {\isasymtriangleright}\ {\isasymupharpoonleft}\isavar{{\isasymGamma}}\ {\isasymturnstile}\ {\isasymupharpoonleft}\isavar{c}{\isasymrbrakk}\ {\isasymLongrightarrow}\ \isavar{{\isasymGamma}}\ {\isasymturnstile}\ \isavar{c}}%
}%
\SNIP{Hybrids-Paper-Statements:thm:ir-not-allI+5-0}{%
\isakeywordONE{thm}\isamarkupfalse%
\ ir{\isacharunderscore}{\kern0pt}not{\isacharunderscore}{\kern0pt}allI%
\isanewline%
}%
\SNIP{Hybrids-Paper-Statements:thm:ir-not-allI+5-1}{%
\isa{{\isasymlbrakk}\isavar{{\isasymGamma}}\ {\isasymturnstile}\ \isactrlbold {\isasymnot}\isavar{f}\ \isactrlbold {\isasymcdot}\ \isavar{a}{\isacharsemicolon}{\kern0pt}\ \isavar{{\isasymGamma}}\ {\isasymturnstile}\ \isavar{a}\ \isactrlbold N{\isasymrbrakk}\ {\isasymLongrightarrow}\ \isavar{{\isasymGamma}}\ {\isasymturnstile}\ \isactrlbold {\isasymnot}\isactrlbold A\ \isactrlbold {\isasymcdot}\ \isavar{f}}%
}%
\SNIP{Hybrids-Paper-Statements:thm:ir-orTI+4-0}{%
\isakeywordONE{thm}\isamarkupfalse%
\ ir{\isacharunderscore}{\kern0pt}orTI%
\isanewline%
}%
\SNIP{Hybrids-Paper-Statements:thm:ir-orTI+4-1}{%
\isa{{\isasymlbrakk}\isavar{{\isasymGamma}}\ {\isasymturnstile}\ \isavar{a}\ \isactrlbold B{\isacharsemicolon}{\kern0pt}\ \isavar{{\isasymGamma}}\ {\isasymturnstile}\ \isavar{b}\ \isactrlbold B{\isasymrbrakk}\ {\isasymLongrightarrow}\ \isavar{{\isasymGamma}}\ {\isasymturnstile}\ \isavar{a}\ \isactrlbold {\isasymor}\ \isavar{b}\ \isactrlbold B}%
}%
\SNIP{Hybrids-Paper-Statements:thm:ir-sub1+6-0}{%
\isakeywordONE{thm}\isamarkupfalse%
\ ir{\isacharunderscore}{\kern0pt}sub{\isadigit{1}}%
\isanewline%
}%
\SNIP{Hybrids-Paper-Statements:thm:ir-sub1+6-1}{%
\isa{{\isasymlbrakk}\isavar{{\isasymGamma}}\ {\isasymturnstile}\ \isavar{c}{\isacharsemicolon}{\kern0pt}\ \isaconst{wfc}\ \isavar{{\isasymGamma}}{\isacharsemicolon}{\kern0pt}\ \isaconst{wft}\ \isavar{s}{\isasymrbrakk}\ {\isasymLongrightarrow}\ {\isacharbrackleft}{\kern0pt}\isavar{v}{\isasymZpinj}\isavar{s}{\isacharbrackright}{\kern0pt}\isavar{{\isasymGamma}}\ {\isasymturnstile}\ {\isacharbrackleft}{\kern0pt}\isavar{v}{\isasymZpinj}\isavar{s}{\isacharbrackright}{\kern0pt}\isavar{c}}%
}%
\SNIP{Hybrids-Paper-Statements:thm:ir-subf+6-0}{%
\isakeywordONE{thm}\isamarkupfalse%
\ ir{\isacharunderscore}{\kern0pt}subf%
\isanewline%
}%
\SNIP{Hybrids-Paper-Statements:thm:ir-subf+6-1}{%
\isa{{\isasymlbrakk}\isavar{{\isasymGamma}}\ {\isasymturnstile}\ \isavar{c}{\isacharsemicolon}{\kern0pt}\ \isaconst{wfc}\ \isavar{{\isasymGamma}}{\isacharsemicolon}{\kern0pt}\ {\isasymAnd}\isabound{v}{\isachardot}{\kern0pt}\ \isaconst{wft}\ {\isacharparenleft}{\kern0pt}\isavar{{\isasymsigma}}\ \isabound{v}{\isacharparenright}{\kern0pt}{\isasymrbrakk}\ {\isasymLongrightarrow}\ {\isacharparenleft}{\kern0pt}{\isasymdownharpoonleft}{\isacharparenright}{\kern0pt}\ \isavar{{\isasymsigma}}\ {\isacharbar}{\kern0pt}{\isacharbackquote}{\kern0pt}{\isacharbar}{\kern0pt}\ \isavar{{\isasymGamma}}\ {\isasymturnstile}\ \isavar{{\isasymsigma}}\ {\isasymdownharpoonleft}\ \isavar{c}}%
}%
\SNIP{Hybrids-Paper-Statements:thm:ir-suc-ne0+8-0}{%
\isakeywordONE{thm}\isamarkupfalse%
\ ir{\isacharunderscore}{\kern0pt}suc{\isacharunderscore}{\kern0pt}ne{\isadigit{0}}%
\isanewline%
}%
\SNIP{Hybrids-Paper-Statements:thm:ir-suc-ne0+8-1}{%
\isa{\isavar{{\isasymGamma}}\ {\isasymturnstile}\ \isavar{a}\ \isactrlbold N\ {\isasymLongrightarrow}\ \isavar{{\isasymGamma}}\ {\isasymturnstile}\ \isactrlbold S\ \isavar{a}\ \isactrlbold {\isasymnoteq}\ \isactrlbold {\isadigit{0}}}%
}%
\SNIP{Hybrids-Paper-Statements:thm:ir-univE+4-0}{%
\isakeywordONE{thm}\isamarkupfalse%
\ ir{\isacharunderscore}{\kern0pt}univE%
\isanewline%
}%
\SNIP{Hybrids-Paper-Statements:thm:ir-univE+4-1}{%
\isa{{\isasymlbrakk}\isavar{{\isasymGamma}}\ {\isasymturnstile}\ \isactrlbold A\ \isactrlbold {\isasymcdot}\ {\isacharparenleft}{\kern0pt}\isactrlbold {\isasymlambda}\isavar{b}{\isacharparenright}{\kern0pt}{\isacharsemicolon}{\kern0pt}\ \isavar{{\isasymGamma}}\ {\isasymturnstile}\ \isavar{j}\ \isactrlbold N{\isasymrbrakk}\ {\isasymLongrightarrow}\ \isavar{{\isasymGamma}}\ {\isasymturnstile}\ \isaconst{bsub}\ \isavar{j}\ \isavar{b}}%
}%
\SNIP{Hybrids-Paper-Statements:thm:ir-weaken0+4-0}{%
\isakeywordONE{thm}\isamarkupfalse%
\ ir{\isacharunderscore}{\kern0pt}weaken{\isadigit{0}}%
\isanewline%
}%
\SNIP{Hybrids-Paper-Statements:thm:ir-weaken0+4-1}{%
\isa{{\isasymemptyset}\ {\isasymturnstile}\ \isavar{c}\ {\isasymLongrightarrow}\ \isavar{{\isasymGamma}}\ {\isasymturnstile}\ \isavar{c}}%
}%
\SNIP{Hybrids-Paper-Statements:thm:ir-weaken-sub+4-0}{%
\isakeywordONE{thm}\isamarkupfalse%
\ ir{\isacharunderscore}{\kern0pt}weaken{\isacharunderscore}{\kern0pt}sub%
\isanewline%
}%
\SNIP{Hybrids-Paper-Statements:thm:ir-weaken-sub+4-1}{%
\isa{{\isasymlbrakk}\isavar{{\isasymGamma}}\ {\isasymturnstile}\ \isavar{c}{\isacharsemicolon}{\kern0pt}\ \isavar{{\isasymGamma}}\ {\isacharbar}{\kern0pt}{\isasymsubseteq}{\isacharbar}{\kern0pt}\ \isavar{{\isasymDelta}}{\isasymrbrakk}\ {\isasymLongrightarrow}\ \isavar{{\isasymDelta}}\ {\isasymturnstile}\ \isavar{c}}%
}%
\SNIP{Hybrids-Paper-Statements:thm:n2pr-derives+4-0}{%
\isakeywordONE{thm}\isamarkupfalse%
\ n{\isadigit{2}}pr{\isacharunderscore}{\kern0pt}derives%
\isanewline%
}%
\SNIP{Hybrids-Paper-Statements:thm:n2pr-derives+4-1}{%
\isa{\isaconst{n{\isadigit{2}}pr}\ {\isacharparenleft}{\kern0pt}{\isasymlambda}\isabound{x}\ \isabound{y}{\isachardot}{\kern0pt}\ {\isasymlbrace}\isaconst{try{\isacharunderscore}{\kern0pt}rule}\ \isaconst{derives}\ \isabound{x}\ \isabound{y}{\isasymrbrace}{\isacharparenright}{\kern0pt}}%
}%
\SNIP{Hybrids-Paper-Statements:thm:rp-allI+4-0}{%
\isakeywordONE{thm}\isamarkupfalse%
\ rp{\isacharunderscore}{\kern0pt}allI%
\isanewline%
}%
\SNIP{Hybrids-Paper-Statements:thm:rp-allI+4-1}{%
\isa{{\isasymlbrakk}\isaconst{wfc}\ \isavar{{\isasymDelta}}{\isacharsemicolon}{\kern0pt}\ {\isasymAnd}\isabound{j}{\isachardot}{\kern0pt}\ {\isasymnot}\ \isaconst{free}\ \isabound{j}\ \isavar{{\isasymDelta}}\ {\isasymLongrightarrow}\ \isaconst{trmVar}\ \isabound{j}\ \isactrlbold N\ {\isasymtriangleright}\ \isavar{{\isasymDelta}}\ {\isasymturnstile}\ \isaconst{bsub}\ {\isacharparenleft}{\kern0pt}\isaconst{trmVar}\ \isabound{j}{\isacharparenright}{\kern0pt}\ \isavar{b}{\isasymrbrakk}\ {\isasymLongrightarrow}\ \isavar{{\isasymDelta}}\ {\isasymturnstile}\ \isactrlbold A\ \isactrlbold {\isasymcdot}\ {\isacharparenleft}{\kern0pt}\isactrlbold {\isasymlambda}\isavar{b}{\isacharparenright}{\kern0pt}}%
}%
\SNIP{Hybrids-Paper-Statements:thm:wpI-all+4-0}{%
\isakeywordONE{thm}\isamarkupfalse%
\ wpI{\isacharunderscore}{\kern0pt}all%
\isanewline%
}%
\SNIP{Hybrids-Paper-Statements:thm:wpI-all+4-1}{%
\isa{{\isasymlbrakk}\isaconst{wfc}\ \isavar{{\isasymGamma}}{\isacharsemicolon}{\kern0pt}\ {\isasymAnd}\isabound{{\isasymDelta}}\ \isabound{j}{\isachardot}{\kern0pt}\ {\isasymlbrakk}\isaconst{wfc}\ \isabound{{\isasymDelta}}{\isacharsemicolon}{\kern0pt}\ {\isasymAnd}\isabound{{\isasymphi}}{\isachardot}{\kern0pt}\ \isavar{{\isasymGamma}}\ {\isasymturnstile}\ \isabound{{\isasymphi}}\ {\isasymLongrightarrow}\ \isabound{{\isasymDelta}}\ {\isasymturnstile}\ \isabound{{\isasymphi}}{\isacharsemicolon}{\kern0pt}\ \isabound{{\isasymDelta}}\ {\isasymturnstile}\ \isabound{j}\ \isactrlbold N{\isasymrbrakk}\ {\isasymLongrightarrow}\ \isabound{{\isasymDelta}}\ {\isasymturnstile}\ \isaconst{bsub}\ \isabound{j}\ \isavar{b}{\isasymrbrakk}\ {\isasymLongrightarrow}\ \isavar{{\isasymGamma}}\ {\isasymturnstile}\ \isactrlbold A\ \isactrlbold {\isasymcdot}\ {\isacharparenleft}{\kern0pt}\isactrlbold {\isasymlambda}\isavar{b}{\isacharparenright}{\kern0pt}}%
}%
\SNIP{Hybrids-Paper-Statements:context:hat-ord+1-0}{%
\isakeywordONE{context}\isamarkupfalse%
\ hat{\isacharunderscore}{\kern0pt}ord%
}%
\SNIP{Hybrids-Paper-Statements:thm:hat-ati+1-0}{%
\isakeywordONE{thm}\isamarkupfalse%
\ hat{\isacharunderscore}{\kern0pt}ati%
\isanewline%
}%
\SNIP{Hybrids-Paper-Statements:thm:hat-ati+1-1}{%
\isa{{\isasymlbrakk}\isaconst{hat{\isacharunderscore}{\kern0pt}ord}\ \isavar{sS}\ \isavar{sEq}\ \isavar{sMem}\ \isavar{sAll}\ \isavar{W}\ \isavar{HS}\ \isavar{ent}\ \isavar{sEmp}\ \isavar{sPair}\ \isavar{sUni}\ \isavar{sPow}\ \isavar{sSep}\ \isavar{sRep}\ \isavar{sOmg}\ \isavar{ord}{\isacharsemicolon}{\kern0pt}\ \isaconst{wfcW}\ \isavar{W}\ \isavar{{\isasymGamma}}{\isacharsemicolon}{\kern0pt}\ \isavar{W}\ \isavar{f}{\isacharsemicolon}{\kern0pt}\ \isavar{ent}\ \isavar{{\isasymGamma}}\ {\isacharparenleft}{\kern0pt}\isactrlbold A\ \isactrlbold {\isasymcdot}\ {\isacharparenleft}{\kern0pt}\isactrlbold {\isasymlambda}{\isacharparenleft}{\kern0pt}{\isacharparenleft}{\kern0pt}{\isasymupharpoonleft}\isavar{f}{\isacharparenright}{\kern0pt}\ \isactrlbold {\isasymcdot}\ \isactrlbold v\isactrlsub {\isadigit{0}}\ \isactrlbold B{\isacharparenright}{\kern0pt}{\isacharparenright}{\kern0pt}{\isacharparenright}{\kern0pt}{\isasymrbrakk}\ {\isasymLongrightarrow}\ \isavar{ent}\ \isavar{{\isasymGamma}}\ {\isacharparenleft}{\kern0pt}\isactrlbold A\ \isactrlbold {\isasymcdot}\ \isavar{f}\ \isactrlbold B{\isacharparenright}{\kern0pt}}%
}%
\SNIP{Hybrids-Paper-Statements:thm:hat-psi-B+1-0}{%
\isakeywordONE{thm}\isamarkupfalse%
\ hat{\isacharunderscore}{\kern0pt}psi{\isacharunderscore}{\kern0pt}B%
\isanewline%
}%
\SNIP{Hybrids-Paper-Statements:thm:hat-psi-B+1-1}{%
\isa{{\isasymlbrakk}\isaconst{hat{\isacharunderscore}{\kern0pt}ord}\ \isavar{sS}\ \isavar{sEq}\ \isavar{sMem}\ \isavar{sAll}\ \isavar{W}\ \isavar{HS}\ \isavar{ent}\ \isavar{sEmp}\ \isavar{sPair}\ \isavar{sUni}\ \isavar{sPow}\ \isavar{sSep}\ \isavar{sRep}\ \isavar{sOmg}\ \isavar{ord}{\isacharsemicolon}{\kern0pt}\ \isaconst{wfcW}\ \isavar{W}\ \isavar{{\isasymDelta}}{\isacharsemicolon}{\kern0pt}\ \isavar{ent}\ \isavar{{\isasymDelta}}\ {\isacharparenleft}{\kern0pt}\isactrlbold A\ \isactrlbold {\isasymcdot}\ {\isacharparenleft}{\kern0pt}\isactrlbold {\isasymlambda}{\isacharparenleft}{\kern0pt}{\isacharparenleft}{\kern0pt}{\isasymupharpoonleft}\isavar{f}{\isacharparenright}{\kern0pt}\ \isactrlbold {\isasymcdot}\ \isactrlbold v\isactrlsub {\isadigit{0}}\ \isactrlbold B{\isacharparenright}{\kern0pt}{\isacharparenright}{\kern0pt}{\isacharparenright}{\kern0pt}{\isacharsemicolon}{\kern0pt}\ \isavar{W}\ \isavar{f}{\isacharsemicolon}{\kern0pt}\ \isavar{ent}\ \isavar{{\isasymDelta}}\ {\isacharparenleft}{\kern0pt}\isavar{sMem}\ \isavar{y}\ {\isacharparenleft}{\kern0pt}\isaconst{gml{\isacharunderscore}{\kern0pt}nat{\isachardot}{\kern0pt}gml{\isacharunderscore}{\kern0pt}N}\ \isavar{sMem}\ \isavar{sAll}\ \isavar{sEmp}\ \isavar{sPair}\ \isavar{sUni}\ \isavar{sPow}\ \isavar{sSep}\ \isavar{sOmg}{\isacharparenright}{\kern0pt}{\isacharparenright}{\kern0pt}{\isasymrbrakk}\ {\isasymLongrightarrow}\ \isavar{ent}\ \isavar{{\isasymDelta}}\ {\isacharparenleft}{\kern0pt}\isaconst{hat{\isacharunderscore}{\kern0pt}ord{\isachardot}{\kern0pt}hat{\isacharunderscore}{\kern0pt}psi}\ \isavar{sEq}\ \isavar{ord}\ \isavar{f}\ \isavar{y}\ \isactrlbold B{\isacharparenright}{\kern0pt}}%
}%
\SNIP{Hybrids-Paper-Statements:thm:hat-surj-N+1-0}{%
\isakeywordONE{thm}\isamarkupfalse%
\ hat{\isacharunderscore}{\kern0pt}surj{\isacharunderscore}{\kern0pt}N%
\isanewline%
}%
\SNIP{Hybrids-Paper-Statements:thm:hat-surj-N+1-1}{%
\isa{{\isasymlbrakk}\isaconst{hat{\isacharunderscore}{\kern0pt}ord}\ \isavar{sS}\ \isavar{sEq}\ \isavar{sMem}\ \isavar{sAll}\ \isavar{W}\ \isavar{HS}\ \isavar{ent}\ \isavar{sEmp}\ \isavar{sPair}\ \isavar{sUni}\ \isavar{sPow}\ \isavar{sSep}\ \isavar{sRep}\ \isavar{sOmg}\ \isavar{ord}{\isacharsemicolon}{\kern0pt}\ \isaconst{wfcW}\ \isavar{W}\ \isavar{{\isasymDelta}}{\isacharsemicolon}{\kern0pt}\ \isavar{ent}\ \isavar{{\isasymDelta}}\ {\isacharparenleft}{\kern0pt}\isavar{sMem}\ \isavar{y}\ {\isacharparenleft}{\kern0pt}\isaconst{gml{\isacharunderscore}{\kern0pt}nat{\isachardot}{\kern0pt}gml{\isacharunderscore}{\kern0pt}N}\ \isavar{sMem}\ \isavar{sAll}\ \isavar{sEmp}\ \isavar{sPair}\ \isavar{sUni}\ \isavar{sPow}\ \isavar{sSep}\ \isavar{sOmg}{\isacharparenright}{\kern0pt}{\isacharparenright}{\kern0pt}{\isasymrbrakk}\ {\isasymLongrightarrow}\ \isavar{ent}\ \isavar{{\isasymDelta}}\ {\isacharparenleft}{\kern0pt}\isaconst{hat{\isacharunderscore}{\kern0pt}ord{\isachardot}{\kern0pt}hat{\isacharunderscore}{\kern0pt}surj}\ \isavar{sEq}\ \isavar{ord}\ \isavar{y}{\isacharparenright}{\kern0pt}}%
}%
\SNIP{Hybrids-Paper-Statements:context:rga-syntax+8-0}{%
\isakeywordONE{context}\isamarkupfalse%
\ rga{\isacharunderscore}{\kern0pt}syntax%
}%
\SNIP{Hybrids-Paper-Statements:thm:hat-ati-inf-sep+1-0}{%
\isakeywordONE{thm}\isamarkupfalse%
\ hat{\isacharunderscore}{\kern0pt}ati{\isacharunderscore}{\kern0pt}inf{\isacharunderscore}{\kern0pt}sep%
\isanewline%
}%
\SNIP{Hybrids-Paper-Statements:thm:hat-ati-inf-sep+1-1}{%
\isa{{\isasymlbrakk}\isaconst{PInf}\ {\isasymin}\ \isavar{gp}{\isacharsemicolon}{\kern0pt}\ \isaconst{PNind}\ {\isasymin}\ \isavar{gp}{\isacharsemicolon}{\kern0pt}\ \isaconst{PFound}\ {\isasymin}\ \isavar{gp}{\isasymrbrakk}\ {\isasymLongrightarrow}\ \isaconst{gzf{\isacharunderscore}{\kern0pt}ent}\ \isavar{gp}\ {\isasymemptyset}\ {\isacharparenleft}{\kern0pt}\isactrlbold A\ \isactrlbold {\isasymcdot}\ \isaconst{rga{\isachardot}{\kern0pt}ofam}\ \isavar{x}\ \isactrlbold B{\isacharparenright}{\kern0pt}\isasep\isanewline%
}%
\SNIP{Hybrids-Paper-Statements:thm:hat-ati-inf-sep+1-2}{%
\isaconst{gzf{\isacharunderscore}{\kern0pt}le}\ \isavar{gp}\ {\isacharbraceleft}{\kern0pt}\isaconst{PNind}{\isacharcomma}{\kern0pt}\ \isaconst{PFound}{\isacharbraceright}{\kern0pt}\ {\isasymLongrightarrow}\ {\isasymexists}\isabound{x}{\isachardot}{\kern0pt}\ \isabound{x}\ {\isasymin}\ {\isacharminus}{\kern0pt}\ \isaconst{diagK}\ {\isasymand}\ {\isasymnot}\ \isaconst{gzf{\isacharunderscore}{\kern0pt}ent}\ \isavar{gp}\ {\isasymemptyset}\ {\isacharparenleft}{\kern0pt}\isactrlbold A\ \isactrlbold {\isasymcdot}\ \isaconst{rga{\isachardot}{\kern0pt}ofam}\ \isabound{x}\ \isactrlbold B{\isacharparenright}{\kern0pt}}%
}%
\SNIP{Hybrids-Paper-Statements:thm:hat-gtgA-cert-unsound+1-0}{%
\isakeywordONE{thm}\isamarkupfalse%
\ hat{\isacharunderscore}{\kern0pt}gtgA{\isacharunderscore}{\kern0pt}cert{\isacharunderscore}{\kern0pt}unsound%
\isanewline%
}%
\SNIP{Hybrids-Paper-Statements:thm:hat-gtgA-cert-unsound+1-1}{%
\isa{{\isasymlbrakk}{\isasymAnd}\isabound{w}{\isachardot}{\kern0pt}\ \isavar{Tr}\ {\isacharparenleft}{\kern0pt}\isactrlbold A\ \isactrlbold {\isasymcdot}\ \isabound{w}{\isacharparenright}{\kern0pt}\ {\isasymLongrightarrow}\ \isaconst{gtg{\isacharunderscore}{\kern0pt}ent}\ \isaconst{UNIV}\ \isaconst{TwA}\ {\isacharbraceleft}{\kern0pt}{\isacharbar}{\kern0pt}\isactrlbold v\isactrlsub {\isadigit{0}}\ \isactrlbold N{\isacharbar}{\kern0pt}{\isacharbraceright}{\kern0pt}\ {\isacharparenleft}{\kern0pt}{\isacharparenleft}{\kern0pt}{\isasymupharpoonleft}\isabound{w}{\isacharparenright}{\kern0pt}\ \isactrlbold {\isasymcdot}\ \isactrlbold v\isactrlsub {\isadigit{0}}{\isacharparenright}{\kern0pt}{\isacharsemicolon}{\kern0pt}\ {\isasymAnd}\isabound{w}{\isachardot}{\kern0pt}\ \isavar{Fa}\ {\isacharparenleft}{\kern0pt}\isactrlbold A\ \isactrlbold {\isasymcdot}\ \isabound{w}{\isacharparenright}{\kern0pt}\ {\isasymLongrightarrow}\ {\isasymexists}\isabound{n}{\isachardot}{\kern0pt}\ \isavar{Fa}\ {\isacharparenleft}{\kern0pt}\isabound{w}\ \isactrlbold {\isasymcdot}\ {\isacharparenleft}{\kern0pt}\isactrlbold n\isabound{n}{\isacharparenright}{\kern0pt}{\isacharparenright}{\kern0pt}{\isacharsemicolon}{\kern0pt}\ {\isasymAnd}\isabound{a}\ \isabound{b}{\isachardot}{\kern0pt}\ \isavar{Tr}\ {\isacharparenleft}{\kern0pt}\isabound{a}\ \isactrlbold {\isasymor}\ \isabound{b}{\isacharparenright}{\kern0pt}\ {\isasymLongrightarrow}\ \isavar{Tr}\ \isabound{a}\ {\isasymor}\ \isavar{Tr}\ \isabound{b}{\isacharsemicolon}{\kern0pt}\ {\isasymAnd}\isabound{a}{\isachardot}{\kern0pt}\ \isavar{Tr}\ {\isacharparenleft}{\kern0pt}\isactrlbold {\isasymnot}\isabound{a}{\isacharparenright}{\kern0pt}\ {\isasymLongrightarrow}\ \isavar{Fa}\ \isabound{a}{\isacharsemicolon}{\kern0pt}\ {\isasymAnd}\isabound{t}{\isachardot}{\kern0pt}\ \isavar{Fa}\ \isabound{t}\ {\isasymLongrightarrow}\ {\isasymnot}\ \isavar{Tr}\ \isabound{t}{\isacharsemicolon}{\kern0pt}\ {\isasymAnd}\isabound{c}{\isachardot}{\kern0pt}\ \isaconst{prf{\isacharunderscore}{\kern0pt}derives{\isachardot}{\kern0pt}entails}\ \isaconst{rga{\isachardot}{\kern0pt}derives}\ {\isasymemptyset}\ \isabound{c}\ {\isasymLongrightarrow}\ \isavar{Tr}\ \isabound{c}{\isasymrbrakk}\ {\isasymLongrightarrow}\ {\isasymexists}\isabound{c}{\isachardot}{\kern0pt}\ \isaconst{wft}\ \isabound{c}\ {\isasymand}\ \isaconst{Syntax{\isacharunderscore}{\kern0pt}Term{\isachardot}{\kern0pt}closed}\ \isabound{c}\ {\isasymand}\ \isaconst{gtg{\isacharunderscore}{\kern0pt}ent}\ \isaconst{UNIV}\ \isaconst{TwA}\ {\isasymemptyset}\ \isabound{c}\ {\isasymand}\ {\isasymnot}\ \isavar{Tr}\ \isabound{c}}%
}%
\SNIP{Hybrids-Paper-Statements:thm:hat-gtgA-not-cert-sound+1-0}{%
\isakeywordONE{thm}\isamarkupfalse%
\ hat{\isacharunderscore}{\kern0pt}gtgA{\isacharunderscore}{\kern0pt}not{\isacharunderscore}{\kern0pt}cert{\isacharunderscore}{\kern0pt}sound%
\isanewline%
}%
\SNIP{Hybrids-Paper-Statements:thm:hat-gtgA-not-cert-sound+1-1}{%
\isa{{\isasymlbrakk}{\isasymAnd}\isabound{w}{\isachardot}{\kern0pt}\ \isavar{Tr}\ {\isacharparenleft}{\kern0pt}\isactrlbold A\ \isactrlbold {\isasymcdot}\ \isabound{w}{\isacharparenright}{\kern0pt}\ {\isasymLongrightarrow}\ \isaconst{gtg{\isacharunderscore}{\kern0pt}ent}\ \isaconst{UNIV}\ \isaconst{TwA}\ {\isacharbraceleft}{\kern0pt}{\isacharbar}{\kern0pt}\isactrlbold v\isactrlsub {\isadigit{0}}\ \isactrlbold N{\isacharbar}{\kern0pt}{\isacharbraceright}{\kern0pt}\ {\isacharparenleft}{\kern0pt}{\isacharparenleft}{\kern0pt}{\isasymupharpoonleft}\isabound{w}{\isacharparenright}{\kern0pt}\ \isactrlbold {\isasymcdot}\ \isactrlbold v\isactrlsub {\isadigit{0}}{\isacharparenright}{\kern0pt}{\isacharsemicolon}{\kern0pt}\ {\isasymAnd}\isabound{w}{\isachardot}{\kern0pt}\ \isavar{Fa}\ {\isacharparenleft}{\kern0pt}\isactrlbold A\ \isactrlbold {\isasymcdot}\ \isabound{w}{\isacharparenright}{\kern0pt}\ {\isasymLongrightarrow}\ {\isasymexists}\isabound{n}{\isachardot}{\kern0pt}\ \isavar{Fa}\ {\isacharparenleft}{\kern0pt}\isabound{w}\ \isactrlbold {\isasymcdot}\ {\isacharparenleft}{\kern0pt}\isactrlbold n\isabound{n}{\isacharparenright}{\kern0pt}{\isacharparenright}{\kern0pt}{\isacharsemicolon}{\kern0pt}\ {\isasymAnd}\isabound{a}\ \isabound{b}{\isachardot}{\kern0pt}\ \isavar{Tr}\ {\isacharparenleft}{\kern0pt}\isabound{a}\ \isactrlbold {\isasymor}\ \isabound{b}{\isacharparenright}{\kern0pt}\ {\isasymLongrightarrow}\ \isavar{Tr}\ \isabound{a}\ {\isasymor}\ \isavar{Tr}\ \isabound{b}{\isacharsemicolon}{\kern0pt}\ {\isasymAnd}\isabound{a}{\isachardot}{\kern0pt}\ \isavar{Tr}\ {\isacharparenleft}{\kern0pt}\isactrlbold {\isasymnot}\isabound{a}{\isacharparenright}{\kern0pt}\ {\isasymLongrightarrow}\ \isavar{Fa}\ \isabound{a}{\isacharsemicolon}{\kern0pt}\ {\isasymAnd}\isabound{t}{\isachardot}{\kern0pt}\ \isavar{Fa}\ \isabound{t}\ {\isasymLongrightarrow}\ {\isasymnot}\ \isavar{Tr}\ \isabound{t}{\isasymrbrakk}\ {\isasymLongrightarrow}\ {\isasymnot}\ {\isacharparenleft}{\kern0pt}{\isasymforall}\isabound{c}{\isachardot}{\kern0pt}\ \isaconst{gtg{\isacharunderscore}{\kern0pt}ent}\ \isaconst{UNIV}\ \isaconst{TwA}\ {\isasymemptyset}\ \isabound{c}\ {\isasymlongrightarrow}\ \isavar{Tr}\ \isabound{c}{\isacharparenright}{\kern0pt}}%
}%
\SNIP{Hybrids-Paper-Statements:thm:hat-gtgA-oga+1-0}{%
\isakeywordONE{thm}\isamarkupfalse%
\ hat{\isacharunderscore}{\kern0pt}gtgA{\isacharunderscore}{\kern0pt}oga%
\isanewline%
}%
\SNIP{Hybrids-Paper-Statements:thm:hat-gtgA-oga+1-1}{%
\isa{\isaconst{prf{\isacharunderscore}{\kern0pt}derives{\isachardot}{\kern0pt}entails}\ \isaconst{oga{\isachardot}{\kern0pt}derives}\ \isavar{{\isasymGamma}}\ \isavar{c}\ {\isasymLongrightarrow}\ \isaconst{gtg{\isacharunderscore}{\kern0pt}ent}\ \isaconst{UNIV}\ \isaconst{TwA}\ \isavar{{\isasymGamma}}\ \isavar{c}}%
}%
\SNIP{Hybrids-Paper-Statements:thm:hat-gtg-ati+1-0}{%
\isakeywordONE{thm}\isamarkupfalse%
\ hat{\isacharunderscore}{\kern0pt}gtg{\isacharunderscore}{\kern0pt}ati%
\isanewline%
}%
\SNIP{Hybrids-Paper-Statements:thm:hat-gtg-ati+1-1}{%
\isa{{\isasymlbrakk}\isaconst{PInf}\ {\isasymin}\ \isavar{gp}{\isacharsemicolon}{\kern0pt}\ \isaconst{PNind}\ {\isasymin}\ \isavar{gp}{\isacharsemicolon}{\kern0pt}\ \isaconst{PFound}\ {\isasymin}\ \isavar{gp}{\isacharsemicolon}{\kern0pt}\ \isaconst{wfcW}\ {\isacharparenleft}{\kern0pt}\isaconst{wftx}\ \isaconst{gzE}{\isacharparenright}{\kern0pt}\ \isavar{{\isasymGamma}}{\isacharsemicolon}{\kern0pt}\ \isaconst{gtg{\isacharunderscore}{\kern0pt}ent}\ \isavar{gp}\ \isavar{lv}\ \isavar{{\isasymGamma}}\ {\isacharparenleft}{\kern0pt}\isactrlbold A\ \isactrlbold {\isasymcdot}\ {\isacharparenleft}{\kern0pt}\isactrlbold {\isasymlambda}{\isacharparenleft}{\kern0pt}{\isacharparenleft}{\kern0pt}{\isasymupharpoonleft}\isavar{u}{\isacharparenright}{\kern0pt}\ \isactrlbold {\isasymcdot}\ \isactrlbold v\isactrlsub {\isadigit{0}}\ \isactrlbold B{\isacharparenright}{\kern0pt}{\isacharparenright}{\kern0pt}{\isacharparenright}{\kern0pt}{\isasymrbrakk}\ {\isasymLongrightarrow}\ \isaconst{gtg{\isacharunderscore}{\kern0pt}ent}\ \isavar{gp}\ \isavar{lv}\ \isavar{{\isasymGamma}}\ {\isacharparenleft}{\kern0pt}\isactrlbold A\ \isactrlbold {\isasymcdot}\ \isavar{u}\ \isactrlbold B{\isacharparenright}{\kern0pt}}%
}%
\SNIP{Hybrids-Paper-Statements:thm:hat-gtg-cert-unsound+1-0}{%
\isakeywordONE{thm}\isamarkupfalse%
\ hat{\isacharunderscore}{\kern0pt}gtg{\isacharunderscore}{\kern0pt}cert{\isacharunderscore}{\kern0pt}unsound%
\isanewline%
}%
\SNIP{Hybrids-Paper-Statements:thm:hat-gtg-cert-unsound+1-1}{%
\isa{{\isasymlbrakk}\isaconst{PInf}\ {\isasymin}\ \isavar{gp}{\isacharsemicolon}{\kern0pt}\ \isaconst{PNind}\ {\isasymin}\ \isavar{gp}{\isacharsemicolon}{\kern0pt}\ \isaconst{PFound}\ {\isasymin}\ \isavar{gp}{\isacharsemicolon}{\kern0pt}\ {\isasymAnd}\isabound{w}{\isachardot}{\kern0pt}\ \isavar{Tr}\ {\isacharparenleft}{\kern0pt}\isactrlbold A\ \isactrlbold {\isasymcdot}\ \isabound{w}{\isacharparenright}{\kern0pt}\ {\isasymLongrightarrow}\ \isaconst{gtg{\isacharunderscore}{\kern0pt}ent}\ \isavar{gp}\ \isavar{lv}\ {\isacharbraceleft}{\kern0pt}{\isacharbar}{\kern0pt}\isactrlbold v\isactrlsub {\isadigit{0}}\ \isactrlbold N{\isacharbar}{\kern0pt}{\isacharbraceright}{\kern0pt}\ {\isacharparenleft}{\kern0pt}{\isacharparenleft}{\kern0pt}{\isasymupharpoonleft}\isabound{w}{\isacharparenright}{\kern0pt}\ \isactrlbold {\isasymcdot}\ \isactrlbold v\isactrlsub {\isadigit{0}}{\isacharparenright}{\kern0pt}{\isacharsemicolon}{\kern0pt}\ {\isasymAnd}\isabound{w}{\isachardot}{\kern0pt}\ \isavar{Fa}\ {\isacharparenleft}{\kern0pt}\isactrlbold A\ \isactrlbold {\isasymcdot}\ \isabound{w}{\isacharparenright}{\kern0pt}\ {\isasymLongrightarrow}\ {\isasymexists}\isabound{n}{\isachardot}{\kern0pt}\ \isavar{Fa}\ {\isacharparenleft}{\kern0pt}\isabound{w}\ \isactrlbold {\isasymcdot}\ {\isacharparenleft}{\kern0pt}\isactrlbold n\isabound{n}{\isacharparenright}{\kern0pt}{\isacharparenright}{\kern0pt}{\isacharsemicolon}{\kern0pt}\ {\isasymAnd}\isabound{a}\ \isabound{b}{\isachardot}{\kern0pt}\ \isavar{Tr}\ {\isacharparenleft}{\kern0pt}\isabound{a}\ \isactrlbold {\isasymor}\ \isabound{b}{\isacharparenright}{\kern0pt}\ {\isasymLongrightarrow}\ \isavar{Tr}\ \isabound{a}\ {\isasymor}\ \isavar{Tr}\ \isabound{b}{\isacharsemicolon}{\kern0pt}\ {\isasymAnd}\isabound{a}{\isachardot}{\kern0pt}\ \isavar{Tr}\ {\isacharparenleft}{\kern0pt}\isactrlbold {\isasymnot}\isabound{a}{\isacharparenright}{\kern0pt}\ {\isasymLongrightarrow}\ \isavar{Fa}\ \isabound{a}{\isacharsemicolon}{\kern0pt}\ {\isasymAnd}\isabound{t}{\isachardot}{\kern0pt}\ \isavar{Fa}\ \isabound{t}\ {\isasymLongrightarrow}\ {\isasymnot}\ \isavar{Tr}\ \isabound{t}{\isacharsemicolon}{\kern0pt}\ {\isasymAnd}\isabound{c}{\isachardot}{\kern0pt}\ \isaconst{prf{\isacharunderscore}{\kern0pt}derives{\isachardot}{\kern0pt}entails}\ \isaconst{rga{\isachardot}{\kern0pt}derives}\ {\isasymemptyset}\ \isabound{c}\ {\isasymLongrightarrow}\ \isavar{Tr}\ \isabound{c}{\isasymrbrakk}\ {\isasymLongrightarrow}\ {\isasymexists}\isabound{c}{\isachardot}{\kern0pt}\ \isaconst{wft}\ \isabound{c}\ {\isasymand}\ \isaconst{Syntax{\isacharunderscore}{\kern0pt}Term{\isachardot}{\kern0pt}closed}\ \isabound{c}\ {\isasymand}\ \isaconst{gtg{\isacharunderscore}{\kern0pt}ent}\ \isavar{gp}\ \isavar{lv}\ {\isasymemptyset}\ \isabound{c}\ {\isasymand}\ {\isasymnot}\ \isavar{Tr}\ \isabound{c}}%
}%
\SNIP{Hybrids-Paper-Statements:thm:hat-gtg-not-cert-sound+1-0}{%
\isakeywordONE{thm}\isamarkupfalse%
\ hat{\isacharunderscore}{\kern0pt}gtg{\isacharunderscore}{\kern0pt}not{\isacharunderscore}{\kern0pt}cert{\isacharunderscore}{\kern0pt}sound%
\isanewline%
}%
\SNIP{Hybrids-Paper-Statements:thm:hat-gtg-not-cert-sound+1-1}{%
\isa{{\isasymlbrakk}\isaconst{PInf}\ {\isasymin}\ \isavar{gp}{\isacharsemicolon}{\kern0pt}\ \isaconst{PNind}\ {\isasymin}\ \isavar{gp}{\isacharsemicolon}{\kern0pt}\ \isaconst{PFound}\ {\isasymin}\ \isavar{gp}{\isacharsemicolon}{\kern0pt}\ {\isasymAnd}\isabound{w}{\isachardot}{\kern0pt}\ \isavar{Tr}\ {\isacharparenleft}{\kern0pt}\isactrlbold A\ \isactrlbold {\isasymcdot}\ \isabound{w}{\isacharparenright}{\kern0pt}\ {\isasymLongrightarrow}\ \isaconst{gtg{\isacharunderscore}{\kern0pt}ent}\ \isavar{gp}\ \isavar{lv}\ {\isacharbraceleft}{\kern0pt}{\isacharbar}{\kern0pt}\isactrlbold v\isactrlsub {\isadigit{0}}\ \isactrlbold N{\isacharbar}{\kern0pt}{\isacharbraceright}{\kern0pt}\ {\isacharparenleft}{\kern0pt}{\isacharparenleft}{\kern0pt}{\isasymupharpoonleft}\isabound{w}{\isacharparenright}{\kern0pt}\ \isactrlbold {\isasymcdot}\ \isactrlbold v\isactrlsub {\isadigit{0}}{\isacharparenright}{\kern0pt}{\isacharsemicolon}{\kern0pt}\ {\isasymAnd}\isabound{w}{\isachardot}{\kern0pt}\ \isavar{Fa}\ {\isacharparenleft}{\kern0pt}\isactrlbold A\ \isactrlbold {\isasymcdot}\ \isabound{w}{\isacharparenright}{\kern0pt}\ {\isasymLongrightarrow}\ {\isasymexists}\isabound{n}{\isachardot}{\kern0pt}\ \isavar{Fa}\ {\isacharparenleft}{\kern0pt}\isabound{w}\ \isactrlbold {\isasymcdot}\ {\isacharparenleft}{\kern0pt}\isactrlbold n\isabound{n}{\isacharparenright}{\kern0pt}{\isacharparenright}{\kern0pt}{\isacharsemicolon}{\kern0pt}\ {\isasymAnd}\isabound{a}\ \isabound{b}{\isachardot}{\kern0pt}\ \isavar{Tr}\ {\isacharparenleft}{\kern0pt}\isabound{a}\ \isactrlbold {\isasymor}\ \isabound{b}{\isacharparenright}{\kern0pt}\ {\isasymLongrightarrow}\ \isavar{Tr}\ \isabound{a}\ {\isasymor}\ \isavar{Tr}\ \isabound{b}{\isacharsemicolon}{\kern0pt}\ {\isasymAnd}\isabound{a}{\isachardot}{\kern0pt}\ \isavar{Tr}\ {\isacharparenleft}{\kern0pt}\isactrlbold {\isasymnot}\isabound{a}{\isacharparenright}{\kern0pt}\ {\isasymLongrightarrow}\ \isavar{Fa}\ \isabound{a}{\isacharsemicolon}{\kern0pt}\ {\isasymAnd}\isabound{t}{\isachardot}{\kern0pt}\ \isavar{Fa}\ \isabound{t}\ {\isasymLongrightarrow}\ {\isasymnot}\ \isavar{Tr}\ \isabound{t}{\isasymrbrakk}\ {\isasymLongrightarrow}\ {\isasymnot}\ {\isacharparenleft}{\kern0pt}{\isasymforall}\isabound{c}{\isachardot}{\kern0pt}\ \isaconst{gtg{\isacharunderscore}{\kern0pt}ent}\ \isavar{gp}\ \isavar{lv}\ {\isasymemptyset}\ \isabound{c}\ {\isasymlongrightarrow}\ \isavar{Tr}\ \isabound{c}{\isacharparenright}{\kern0pt}}%
}%
\SNIP{Hybrids-Paper-Statements:thm:hat-gtg-oga+1-0}{%
\isakeywordONE{thm}\isamarkupfalse%
\ hat{\isacharunderscore}{\kern0pt}gtg{\isacharunderscore}{\kern0pt}oga%
\isanewline%
}%
\SNIP{Hybrids-Paper-Statements:thm:hat-gtg-oga+1-1}{%
\isa{{\isasymlbrakk}\isaconst{PInf}\ {\isasymin}\ \isavar{gp}{\isacharsemicolon}{\kern0pt}\ \isaconst{PNind}\ {\isasymin}\ \isavar{gp}{\isacharsemicolon}{\kern0pt}\ \isaconst{PFound}\ {\isasymin}\ \isavar{gp}{\isacharsemicolon}{\kern0pt}\ \isaconst{prf{\isacharunderscore}{\kern0pt}derives{\isachardot}{\kern0pt}entails}\ \isaconst{oga{\isachardot}{\kern0pt}derives}\ \isavar{{\isasymGamma}}\ \isavar{c}{\isasymrbrakk}\ {\isasymLongrightarrow}\ \isaconst{gtg{\isacharunderscore}{\kern0pt}ent}\ \isavar{gp}\ \isavar{lv}\ \isavar{{\isasymGamma}}\ \isavar{c}}%
}%
\SNIP{Hybrids-Paper-Statements:thm:hat-gtg-re+1-0}{%
\isakeywordONE{thm}\isamarkupfalse%
\ hat{\isacharunderscore}{\kern0pt}gtg{\isacharunderscore}{\kern0pt}re%
\isanewline%
}%
\SNIP{Hybrids-Paper-Statements:thm:hat-gtg-re+1-1}{%
\isa{\isaconst{renp}\ {\isacharparenleft}{\kern0pt}{\isasymlambda}\isabound{x}{\isachardot}{\kern0pt}\ \isaconst{gtg{\isacharunderscore}{\kern0pt}ent}\ \isavar{gp}\ \isavar{lv}\ {\isasymemptyset}\ {\isacharparenleft}{\kern0pt}\isaconst{rga{\isachardot}{\kern0pt}ouniv}\ \isabound{x}{\isacharparenright}{\kern0pt}{\isacharparenright}{\kern0pt}}%
}%
\SNIP{Hybrids-Paper-Statements:thm:hat-gzf-ati+1-0}{%
\isakeywordONE{thm}\isamarkupfalse%
\ hat{\isacharunderscore}{\kern0pt}gzf{\isacharunderscore}{\kern0pt}ati%
\isanewline%
}%
\SNIP{Hybrids-Paper-Statements:thm:hat-gzf-ati+1-1}{%
\isa{{\isasymlbrakk}\isaconst{PInf}\ {\isasymin}\ \isavar{gp}{\isacharsemicolon}{\kern0pt}\ \isaconst{PNind}\ {\isasymin}\ \isavar{gp}{\isacharsemicolon}{\kern0pt}\ \isaconst{PFound}\ {\isasymin}\ \isavar{gp}{\isacharsemicolon}{\kern0pt}\ \isaconst{wfcW}\ {\isacharparenleft}{\kern0pt}\isaconst{wftx}\ \isaconst{gzE}{\isacharparenright}{\kern0pt}\ \isavar{{\isasymGamma}}{\isacharsemicolon}{\kern0pt}\ \isaconst{gzf{\isacharunderscore}{\kern0pt}ent}\ \isavar{gp}\ \isavar{{\isasymGamma}}\ {\isacharparenleft}{\kern0pt}\isactrlbold A\ \isactrlbold {\isasymcdot}\ {\isacharparenleft}{\kern0pt}\isactrlbold {\isasymlambda}{\isacharparenleft}{\kern0pt}{\isacharparenleft}{\kern0pt}{\isasymupharpoonleft}\isavar{u}{\isacharparenright}{\kern0pt}\ \isactrlbold {\isasymcdot}\ \isactrlbold v\isactrlsub {\isadigit{0}}\ \isactrlbold B{\isacharparenright}{\kern0pt}{\isacharparenright}{\kern0pt}{\isacharparenright}{\kern0pt}{\isasymrbrakk}\ {\isasymLongrightarrow}\ \isaconst{gzf{\isacharunderscore}{\kern0pt}ent}\ \isavar{gp}\ \isavar{{\isasymGamma}}\ {\isacharparenleft}{\kern0pt}\isactrlbold A\ \isactrlbold {\isasymcdot}\ \isavar{u}\ \isactrlbold B{\isacharparenright}{\kern0pt}}%
}%
\SNIP{Hybrids-Paper-Statements:thm:hat-gzf-cert-unsound+1-0}{%
\isakeywordONE{thm}\isamarkupfalse%
\ hat{\isacharunderscore}{\kern0pt}gzf{\isacharunderscore}{\kern0pt}cert{\isacharunderscore}{\kern0pt}unsound%
\isanewline%
}%
\SNIP{Hybrids-Paper-Statements:thm:hat-gzf-cert-unsound+1-1}{%
\isa{{\isasymlbrakk}\isaconst{PInf}\ {\isasymin}\ \isavar{gp}{\isacharsemicolon}{\kern0pt}\ \isaconst{PNind}\ {\isasymin}\ \isavar{gp}{\isacharsemicolon}{\kern0pt}\ \isaconst{PFound}\ {\isasymin}\ \isavar{gp}{\isacharsemicolon}{\kern0pt}\ {\isasymAnd}\isabound{w}{\isachardot}{\kern0pt}\ \isavar{Tr}\ {\isacharparenleft}{\kern0pt}\isactrlbold A\ \isactrlbold {\isasymcdot}\ \isabound{w}{\isacharparenright}{\kern0pt}\ {\isasymLongrightarrow}\ \isaconst{gzf{\isacharunderscore}{\kern0pt}ent}\ \isavar{gp}\ {\isacharbraceleft}{\kern0pt}{\isacharbar}{\kern0pt}\isactrlbold v\isactrlsub {\isadigit{0}}\ \isactrlbold N{\isacharbar}{\kern0pt}{\isacharbraceright}{\kern0pt}\ {\isacharparenleft}{\kern0pt}{\isacharparenleft}{\kern0pt}{\isasymupharpoonleft}\isabound{w}{\isacharparenright}{\kern0pt}\ \isactrlbold {\isasymcdot}\ \isactrlbold v\isactrlsub {\isadigit{0}}{\isacharparenright}{\kern0pt}{\isacharsemicolon}{\kern0pt}\ {\isasymAnd}\isabound{w}{\isachardot}{\kern0pt}\ \isavar{Fa}\ {\isacharparenleft}{\kern0pt}\isactrlbold A\ \isactrlbold {\isasymcdot}\ \isabound{w}{\isacharparenright}{\kern0pt}\ {\isasymLongrightarrow}\ {\isasymexists}\isabound{n}{\isachardot}{\kern0pt}\ \isavar{Fa}\ {\isacharparenleft}{\kern0pt}\isabound{w}\ \isactrlbold {\isasymcdot}\ {\isacharparenleft}{\kern0pt}\isactrlbold n\isabound{n}{\isacharparenright}{\kern0pt}{\isacharparenright}{\kern0pt}{\isacharsemicolon}{\kern0pt}\ {\isasymAnd}\isabound{a}\ \isabound{b}{\isachardot}{\kern0pt}\ \isavar{Tr}\ {\isacharparenleft}{\kern0pt}\isabound{a}\ \isactrlbold {\isasymor}\ \isabound{b}{\isacharparenright}{\kern0pt}\ {\isasymLongrightarrow}\ \isavar{Tr}\ \isabound{a}\ {\isasymor}\ \isavar{Tr}\ \isabound{b}{\isacharsemicolon}{\kern0pt}\ {\isasymAnd}\isabound{a}{\isachardot}{\kern0pt}\ \isavar{Tr}\ {\isacharparenleft}{\kern0pt}\isactrlbold {\isasymnot}\isabound{a}{\isacharparenright}{\kern0pt}\ {\isasymLongrightarrow}\ \isavar{Fa}\ \isabound{a}{\isacharsemicolon}{\kern0pt}\ {\isasymAnd}\isabound{t}{\isachardot}{\kern0pt}\ \isavar{Fa}\ \isabound{t}\ {\isasymLongrightarrow}\ {\isasymnot}\ \isavar{Tr}\ \isabound{t}{\isacharsemicolon}{\kern0pt}\ {\isasymAnd}\isabound{c}{\isachardot}{\kern0pt}\ \isaconst{prf{\isacharunderscore}{\kern0pt}derives{\isachardot}{\kern0pt}entails}\ \isaconst{rga{\isachardot}{\kern0pt}derives}\ {\isasymemptyset}\ \isabound{c}\ {\isasymLongrightarrow}\ \isavar{Tr}\ \isabound{c}{\isasymrbrakk}\ {\isasymLongrightarrow}\ {\isasymexists}\isabound{c}{\isachardot}{\kern0pt}\ \isaconst{wft}\ \isabound{c}\ {\isasymand}\ \isaconst{Syntax{\isacharunderscore}{\kern0pt}Term{\isachardot}{\kern0pt}closed}\ \isabound{c}\ {\isasymand}\ \isaconst{gzf{\isacharunderscore}{\kern0pt}ent}\ \isavar{gp}\ {\isasymemptyset}\ \isabound{c}\ {\isasymand}\ {\isasymnot}\ \isavar{Tr}\ \isabound{c}}%
}%
\SNIP{Hybrids-Paper-Statements:thm:hat-gzf-not-cert-sound+1-0}{%
\isakeywordONE{thm}\isamarkupfalse%
\ hat{\isacharunderscore}{\kern0pt}gzf{\isacharunderscore}{\kern0pt}not{\isacharunderscore}{\kern0pt}cert{\isacharunderscore}{\kern0pt}sound%
\isanewline%
}%
\SNIP{Hybrids-Paper-Statements:thm:hat-gzf-not-cert-sound+1-1}{%
\isa{{\isasymlbrakk}\isaconst{PInf}\ {\isasymin}\ \isavar{gp}{\isacharsemicolon}{\kern0pt}\ \isaconst{PNind}\ {\isasymin}\ \isavar{gp}{\isacharsemicolon}{\kern0pt}\ \isaconst{PFound}\ {\isasymin}\ \isavar{gp}{\isacharsemicolon}{\kern0pt}\ {\isasymAnd}\isabound{w}{\isachardot}{\kern0pt}\ \isavar{Tr}\ {\isacharparenleft}{\kern0pt}\isactrlbold A\ \isactrlbold {\isasymcdot}\ \isabound{w}{\isacharparenright}{\kern0pt}\ {\isasymLongrightarrow}\ \isaconst{gzf{\isacharunderscore}{\kern0pt}ent}\ \isavar{gp}\ {\isacharbraceleft}{\kern0pt}{\isacharbar}{\kern0pt}\isactrlbold v\isactrlsub {\isadigit{0}}\ \isactrlbold N{\isacharbar}{\kern0pt}{\isacharbraceright}{\kern0pt}\ {\isacharparenleft}{\kern0pt}{\isacharparenleft}{\kern0pt}{\isasymupharpoonleft}\isabound{w}{\isacharparenright}{\kern0pt}\ \isactrlbold {\isasymcdot}\ \isactrlbold v\isactrlsub {\isadigit{0}}{\isacharparenright}{\kern0pt}{\isacharsemicolon}{\kern0pt}\ {\isasymAnd}\isabound{w}{\isachardot}{\kern0pt}\ \isavar{Fa}\ {\isacharparenleft}{\kern0pt}\isactrlbold A\ \isactrlbold {\isasymcdot}\ \isabound{w}{\isacharparenright}{\kern0pt}\ {\isasymLongrightarrow}\ {\isasymexists}\isabound{n}{\isachardot}{\kern0pt}\ \isavar{Fa}\ {\isacharparenleft}{\kern0pt}\isabound{w}\ \isactrlbold {\isasymcdot}\ {\isacharparenleft}{\kern0pt}\isactrlbold n\isabound{n}{\isacharparenright}{\kern0pt}{\isacharparenright}{\kern0pt}{\isacharsemicolon}{\kern0pt}\ {\isasymAnd}\isabound{a}\ \isabound{b}{\isachardot}{\kern0pt}\ \isavar{Tr}\ {\isacharparenleft}{\kern0pt}\isabound{a}\ \isactrlbold {\isasymor}\ \isabound{b}{\isacharparenright}{\kern0pt}\ {\isasymLongrightarrow}\ \isavar{Tr}\ \isabound{a}\ {\isasymor}\ \isavar{Tr}\ \isabound{b}{\isacharsemicolon}{\kern0pt}\ {\isasymAnd}\isabound{a}{\isachardot}{\kern0pt}\ \isavar{Tr}\ {\isacharparenleft}{\kern0pt}\isactrlbold {\isasymnot}\isabound{a}{\isacharparenright}{\kern0pt}\ {\isasymLongrightarrow}\ \isavar{Fa}\ \isabound{a}{\isacharsemicolon}{\kern0pt}\ {\isasymAnd}\isabound{t}{\isachardot}{\kern0pt}\ \isavar{Fa}\ \isabound{t}\ {\isasymLongrightarrow}\ {\isasymnot}\ \isavar{Tr}\ \isabound{t}{\isasymrbrakk}\ {\isasymLongrightarrow}\ {\isasymnot}\ {\isacharparenleft}{\kern0pt}{\isasymforall}\isabound{c}{\isachardot}{\kern0pt}\ \isaconst{gzf{\isacharunderscore}{\kern0pt}ent}\ \isavar{gp}\ {\isasymemptyset}\ \isabound{c}\ {\isasymlongrightarrow}\ \isavar{Tr}\ \isabound{c}{\isacharparenright}{\kern0pt}}%
}%
\SNIP{Hybrids-Paper-Statements:thm:hat-gzf-oga+1-0}{%
\isakeywordONE{thm}\isamarkupfalse%
\ hat{\isacharunderscore}{\kern0pt}gzf{\isacharunderscore}{\kern0pt}oga%
\isanewline%
}%
\SNIP{Hybrids-Paper-Statements:thm:hat-gzf-oga+1-1}{%
\isa{{\isasymlbrakk}\isaconst{PInf}\ {\isasymin}\ \isavar{gp}{\isacharsemicolon}{\kern0pt}\ \isaconst{PNind}\ {\isasymin}\ \isavar{gp}{\isacharsemicolon}{\kern0pt}\ \isaconst{PFound}\ {\isasymin}\ \isavar{gp}{\isacharsemicolon}{\kern0pt}\ \isaconst{prf{\isacharunderscore}{\kern0pt}derives{\isachardot}{\kern0pt}entails}\ \isaconst{oga{\isachardot}{\kern0pt}derives}\ \isavar{{\isasymGamma}}\ \isavar{c}{\isasymrbrakk}\ {\isasymLongrightarrow}\ \isaconst{gzf{\isacharunderscore}{\kern0pt}ent}\ \isavar{gp}\ \isavar{{\isasymGamma}}\ \isavar{c}}%
}%
\SNIP{Hybrids-Paper-Statements:thm:hat-hft-id+1-0}{%
\isakeywordONE{thm}\isamarkupfalse%
\ hat{\isacharunderscore}{\kern0pt}hft{\isacharunderscore}{\kern0pt}id%
\isanewline%
}%
\SNIP{Hybrids-Paper-Statements:thm:hat-hft-id+1-1}{%
\isa{\isaconst{wft}\ \isavar{c}\ {\isasymLongrightarrow}\ \isaconst{gpg{\isacharunderscore}{\kern0pt}hft}\ \isavar{c}\ {\isacharequal}{\kern0pt}\ \isavar{c}}%
}%
\SNIP{Hybrids-Paper-Statements:thm:hat-nf-ati-not-admissible+1-0}{%
\isakeywordONE{thm}\isamarkupfalse%
\ hat{\isacharunderscore}{\kern0pt}nf{\isacharunderscore}{\kern0pt}ati{\isacharunderscore}{\kern0pt}not{\isacharunderscore}{\kern0pt}admissible%
\isanewline%
}%
\SNIP{Hybrids-Paper-Statements:thm:hat-nf-ati-not-admissible+1-1}{%
\isa{\isaconst{gzf{\isacharunderscore}{\kern0pt}le}\ \isavar{gp}\ {\isacharbraceleft}{\kern0pt}\isaconst{PNind}{\isacharcomma}{\kern0pt}\ \isaconst{PFound}{\isacharbraceright}{\kern0pt}\ {\isasymLongrightarrow}\ {\isasymnot}\ {\isacharparenleft}{\kern0pt}{\isasymforall}\isabound{{\isasymGamma}}\ \isabound{u}{\isachardot}{\kern0pt}\ \isaconst{gzf{\isacharunderscore}{\kern0pt}ent}\ \isavar{gp}\ \isabound{{\isasymGamma}}\ {\isacharparenleft}{\kern0pt}\isactrlbold A\ \isactrlbold {\isasymcdot}\ {\isacharparenleft}{\kern0pt}\isactrlbold {\isasymlambda}{\isacharparenleft}{\kern0pt}{\isacharparenleft}{\kern0pt}{\isasymupharpoonleft}\isabound{u}{\isacharparenright}{\kern0pt}\ \isactrlbold {\isasymcdot}\ \isactrlbold v\isactrlsub {\isadigit{0}}\ \isactrlbold B{\isacharparenright}{\kern0pt}{\isacharparenright}{\kern0pt}{\isacharparenright}{\kern0pt}\ {\isasymlongrightarrow}\ \isaconst{gzf{\isacharunderscore}{\kern0pt}ent}\ \isavar{gp}\ \isabound{{\isasymGamma}}\ {\isacharparenleft}{\kern0pt}\isactrlbold A\ \isactrlbold {\isasymcdot}\ \isabound{u}\ \isactrlbold B{\isacharparenright}{\kern0pt}{\isacharparenright}{\kern0pt}}%
}%
\SNIP{Hybrids-Paper-Statements:thm:hat-nf-not-dec+1-0}{%
\isakeywordONE{thm}\isamarkupfalse%
\ hat{\isacharunderscore}{\kern0pt}nf{\isacharunderscore}{\kern0pt}not{\isacharunderscore}{\kern0pt}dec%
\isanewline%
}%
\SNIP{Hybrids-Paper-Statements:thm:hat-nf-not-dec+1-1}{%
\isa{\isaconst{gzf{\isacharunderscore}{\kern0pt}le}\ \isavar{gp}\ {\isacharbraceleft}{\kern0pt}\isaconst{PNind}{\isacharcomma}{\kern0pt}\ \isaconst{PFound}{\isacharbraceright}{\kern0pt}\ {\isasymLongrightarrow}\ {\isasymexists}\isabound{x}{\isachardot}{\kern0pt}\ \isabound{x}\ {\isasymin}\ {\isacharminus}{\kern0pt}\ \isaconst{diagK}\ {\isasymand}\ {\isasymnot}\ \isaconst{gzf{\isacharunderscore}{\kern0pt}ent}\ \isavar{gp}\ {\isasymemptyset}\ {\isacharparenleft}{\kern0pt}\isactrlbold A\ \isactrlbold {\isasymcdot}\ \isaconst{rga{\isachardot}{\kern0pt}ofam}\ \isabound{x}\ \isactrlbold B{\isacharparenright}{\kern0pt}}%
}%
\SNIP{Hybrids-Paper-Statements:thm:cz-gzf-zfa-inf+1-0}{%
\isakeywordONE{thm}\isamarkupfalse%
\ cz{\isacharunderscore}{\kern0pt}gzf{\isacharunderscore}{\kern0pt}zfa{\isacharunderscore}{\kern0pt}inf%
\isanewline%
}%
\SNIP{Hybrids-Paper-Statements:thm:cz-gzf-zfa-inf+1-1}{%
\isa{{\isasymlbrakk}\isaconst{PNind}\ {\isasymin}\ \isavar{gp}{\isacharsemicolon}{\kern0pt}\ \isaconst{PSati}\ {\isasymin}\ \isavar{gp}{\isacharsemicolon}{\kern0pt}\ \isaconst{PInf}\ {\isasymin}\ \isavar{gp}{\isasymrbrakk}\ {\isasymLongrightarrow}\ \isaconst{cz{\isacharunderscore}{\kern0pt}zfa{\isacharunderscore}{\kern0pt}inf}\ \isaconst{gzS}\ \isaconst{gzEq}\ \isaconst{gzMem}\ \isaconst{gzAll}\ {\isacharparenleft}{\kern0pt}\isaconst{wftx}\ \isaconst{gzE}{\isacharparenright}{\kern0pt}\ {\isacharparenleft}{\kern0pt}\isaconst{hstepx}\ \isaconst{gzE}{\isacharparenright}{\kern0pt}\ {\isacharparenleft}{\kern0pt}\isaconst{gzf{\isacharunderscore}{\kern0pt}ent}\ \isavar{gp}{\isacharparenright}{\kern0pt}\ \isaconst{gzPair}\ \isaconst{gzUni}\ \isaconst{gzSep}\ \isaconst{gzEmp}\ \isaconst{gzRep}\ \isaconst{gzPow}\ \isaconst{gzCh}\ \isaconst{gzOmg}}%
}%
\SNIP{Hybrids-Paper-Statements:thm:cz-zf-consistent-of-internalS+1-0}{%
\isakeywordONE{thm}\isamarkupfalse%
\ cz{\isacharunderscore}{\kern0pt}zf{\isacharunderscore}{\kern0pt}consistent{\isacharunderscore}{\kern0pt}of{\isacharunderscore}{\kern0pt}internalS%
\isanewline%
}%
\SNIP{Hybrids-Paper-Statements:thm:cz-zf-consistent-of-internalS+1-1}{%
\isa{{\isasymlbrakk}\isaconst{PNind}\ {\isasymin}\ \isavar{gp}{\isacharsemicolon}{\kern0pt}\ \isaconst{PSati}\ {\isasymin}\ \isavar{gp}{\isacharsemicolon}{\kern0pt}\ \isaconst{PInf}\ {\isasymin}\ \isavar{gp}{\isacharsemicolon}{\kern0pt}\ {\isasymnot}\ \isaconst{gzf{\isacharunderscore}{\kern0pt}ent}\ \isavar{gp}\ {\isacharbraceleft}{\kern0pt}{\isacharbar}{\kern0pt}{\isacharbar}{\kern0pt}{\isacharbraceright}{\kern0pt}\ {\isacharparenleft}{\kern0pt}\isactrlbold {\isadigit{0}}\ \isactrlbold {\isacharequal}{\kern0pt}\ \isactrlbold {\isadigit{1}}{\isacharparenright}{\kern0pt}{\isasymrbrakk}\ {\isasymLongrightarrow}\ {\isasymnexists}\isabound{P}{\isachardot}{\kern0pt}\ \isaconst{prf{\isacharunderscore}{\kern0pt}derives{\isachardot}{\kern0pt}valid}\ {\isacharparenleft}{\kern0pt}\isaconst{zf{\isacharunderscore}{\kern0pt}syntax{\isachardot}{\kern0pt}derives}\ {\isasymlbrace}\isaconst{roNot}{\isasymrbrace}\ {\isasymlbrace}\isaconst{roOr}{\isasymrbrace}\ {\isasymlbrace}\isaconst{roEq}{\isasymrbrace}\ {\isadigit{1}}{\isadigit{0}}\ {\isadigit{1}}{\isadigit{1}}\ \isavar{wac}{\isacharparenright}{\kern0pt}\ \isabound{P}\ {\isasymand}\ \isaconst{zf{\isacharunderscore}{\kern0pt}syntax{\isachardot}{\kern0pt}zz{\isacharunderscore}{\kern0pt}zwf{\isacharunderscore}{\kern0pt}prf}\ {\isasymlbrace}\isaconst{roNot}{\isasymrbrace}\ {\isasymlbrace}\isaconst{roOr}{\isasymrbrace}\ {\isasymlbrace}\isaconst{roEq}{\isasymrbrace}\ {\isadigit{1}}{\isadigit{0}}\ {\isadigit{1}}{\isadigit{1}}\ \isabound{P}\ {\isasymand}\ \isabound{P}\ {\isasymC}{\isasymlbrakk}{\isacharbraceleft}{\kern0pt}{\isacharbar}{\kern0pt}{\isacharbar}{\kern0pt}{\isacharbraceright}{\kern0pt}\ {\isasymturnstile}\ \isactrlbold {\isasymnot}\isactrlbold v\isactrlsub {\isadigit{0}}\ \isactrlbold {\isacharequal}{\kern0pt}\ \isactrlbold v\isactrlsub {\isadigit{0}}{\isasymrbrakk}}%
}%
\SNIP{Hybrids-Paper-Statements:thm:cz-zf-transfer-internalS-fin+1-0}{%
\isakeywordONE{thm}\isamarkupfalse%
\ cz{\isacharunderscore}{\kern0pt}zf{\isacharunderscore}{\kern0pt}transfer{\isacharunderscore}{\kern0pt}internalS{\isacharunderscore}{\kern0pt}fin%
\isanewline%
}%
\SNIP{Hybrids-Paper-Statements:thm:cz-zf-transfer-internalS-fin+1-1}{%
\isa{{\isasymlbrakk}\isaconst{PNind}\ {\isasymin}\ \isavar{gp}{\isacharsemicolon}{\kern0pt}\ \isaconst{PSati}\ {\isasymin}\ \isavar{gp}{\isacharsemicolon}{\kern0pt}\ \isaconst{prf{\isacharunderscore}{\kern0pt}derives{\isachardot}{\kern0pt}valid}\ {\isacharparenleft}{\kern0pt}\isaconst{gz{\isacharunderscore}{\kern0pt}zder}\ \isavar{Dn}\ {\isacharparenleft}{\kern0pt}{\isasymlambda}\isabound{c}{\isachardot}{\kern0pt}\ \isabound{c}\ {\isasymnoteq}\ \isaconst{zf{\isacharunderscore}{\kern0pt}syntax{\isachardot}{\kern0pt}zf{\isacharunderscore}{\kern0pt}inf}\ {\isasymlbrace}\isaconst{roNot}{\isasymrbrace}\ {\isasymlbrace}\isaconst{roOr}{\isasymrbrace}\ {\isasymlbrace}\isaconst{roEq}{\isasymrbrace}\ {\isadigit{1}}{\isadigit{0}}\ {\isadigit{1}}{\isadigit{1}}{\isacharparenright}{\kern0pt}\ \isavar{wac}{\isacharparenright}{\kern0pt}\ \isavar{P}{\isacharsemicolon}{\kern0pt}\ \isaconst{zf{\isacharunderscore}{\kern0pt}syntax{\isachardot}{\kern0pt}zz{\isacharunderscore}{\kern0pt}zwf{\isacharunderscore}{\kern0pt}prf}\ {\isasymlbrace}\isaconst{roNot}{\isasymrbrace}\ {\isasymlbrace}\isaconst{roOr}{\isasymrbrace}\ {\isasymlbrace}\isaconst{roEq}{\isasymrbrace}\ {\isadigit{1}}{\isadigit{0}}\ {\isadigit{1}}{\isadigit{1}}\ \isavar{P}{\isacharsemicolon}{\kern0pt}\ \isavar{P}\ {\isasymC}{\isasymlbrakk}{\isacharbraceleft}{\kern0pt}{\isacharbar}{\kern0pt}{\isacharbar}{\kern0pt}{\isacharbraceright}{\kern0pt}\ {\isasymturnstile}\ \isactrlbold {\isasymnot}\isactrlbold v\isactrlsub {\isadigit{0}}\ \isactrlbold {\isacharequal}{\kern0pt}\ \isactrlbold v\isactrlsub {\isadigit{0}}{\isasymrbrakk}{\isasymrbrakk}\ {\isasymLongrightarrow}\ \isaconst{gzf{\isacharunderscore}{\kern0pt}ent}\ \isavar{gp}\ {\isacharbraceleft}{\kern0pt}{\isacharbar}{\kern0pt}{\isacharbar}{\kern0pt}{\isacharbraceright}{\kern0pt}\ {\isacharparenleft}{\kern0pt}\isactrlbold {\isadigit{0}}\ \isactrlbold {\isacharequal}{\kern0pt}\ \isactrlbold {\isadigit{1}}{\isacharparenright}{\kern0pt}}%
}%
\SNIP{Hybrids-Paper-Statements:thm:gml-fin-fin0-ent+1-0}{%
\isakeywordONE{thm}\isamarkupfalse%
\ gml{\isacharunderscore}{\kern0pt}fin{\isacharunderscore}{\kern0pt}fin{\isadigit{0}}{\isacharunderscore}{\kern0pt}ent%
\isanewline%
}%
\SNIP{Hybrids-Paper-Statements:thm:gml-fin-fin0-ent+1-1}{%
\isa{\isaconst{gml{\isacharunderscore}{\kern0pt}der{\isacharunderscore}{\kern0pt}fin}\ {\isacharparenleft}{\kern0pt}\isaconst{JEl}\ {\isacharbrackleft}{\kern0pt}{\isacharbrackright}{\kern0pt}\ \isavar{c}\ {\isacharparenleft}{\kern0pt}\isaconst{gmlFin}\ {\isadigit{0}}{\isacharparenright}{\kern0pt}{\isacharparenright}{\kern0pt}\ {\isasymLongrightarrow}\ \isaconst{gzf{\isacharunderscore}{\kern0pt}ent}\ \isavar{gp}\ {\isacharbraceleft}{\kern0pt}{\isacharbar}{\kern0pt}{\isacharbar}{\kern0pt}{\isacharbraceright}{\kern0pt}\ {\isacharparenleft}{\kern0pt}\isactrlbold {\isadigit{0}}\ \isactrlbold {\isacharequal}{\kern0pt}\ \isactrlbold {\isadigit{1}}{\isacharparenright}{\kern0pt}}%
}%
\SNIP{Hybrids-Paper-Statements:thm:gml-fin-neq-ent+1-0}{%
\isakeywordONE{thm}\isamarkupfalse%
\ gml{\isacharunderscore}{\kern0pt}fin{\isacharunderscore}{\kern0pt}neq{\isacharunderscore}{\kern0pt}ent%
\isanewline%
}%
\SNIP{Hybrids-Paper-Statements:thm:gml-fin-neq-ent+1-1}{%
\isa{\isaconst{gml{\isacharunderscore}{\kern0pt}der{\isacharunderscore}{\kern0pt}fin}\ {\isacharparenleft}{\kern0pt}\isaconst{JElEq}\ {\isacharbrackleft}{\kern0pt}{\isacharbrackright}{\kern0pt}\ {\isacharparenleft}{\kern0pt}\isaconst{gmlFinEl}\ {\isadigit{2}}\ {\isadigit{0}}{\isacharparenright}{\kern0pt}\ {\isacharparenleft}{\kern0pt}\isaconst{gmlFinEl}\ {\isadigit{2}}\ {\isadigit{1}}{\isacharparenright}{\kern0pt}\ {\isacharparenleft}{\kern0pt}\isaconst{gmlFin}\ {\isadigit{2}}{\isacharparenright}{\kern0pt}{\isacharparenright}{\kern0pt}\ {\isasymLongrightarrow}\ \isaconst{gzf{\isacharunderscore}{\kern0pt}ent}\ \isavar{gp}\ {\isacharbraceleft}{\kern0pt}{\isacharbar}{\kern0pt}{\isacharbar}{\kern0pt}{\isacharbraceright}{\kern0pt}\ {\isacharparenleft}{\kern0pt}\isactrlbold {\isadigit{0}}\ \isactrlbold {\isacharequal}{\kern0pt}\ \isactrlbold {\isadigit{1}}{\isacharparenright}{\kern0pt}}%
}%
\SNIP{Hybrids-Paper-Statements:thm:gml-nat-gzf+1-0}{%
\isakeywordONE{thm}\isamarkupfalse%
\ gml{\isacharunderscore}{\kern0pt}nat{\isacharunderscore}{\kern0pt}gzf%
\isanewline%
}%
\SNIP{Hybrids-Paper-Statements:thm:gml-nat-gzf+1-1}{%
\isa{\isaconst{PInf}\ {\isasymin}\ \isavar{gp}\ {\isasymLongrightarrow}\ \isaconst{gml{\isacharunderscore}{\kern0pt}nat}\ \isaconst{gzS}\ \isaconst{gzEq}\ \isaconst{gzMem}\ \isaconst{gzAll}\ {\isacharparenleft}{\kern0pt}\isaconst{wftx}\ \isaconst{gzE}{\isacharparenright}{\kern0pt}\ {\isacharparenleft}{\kern0pt}\isaconst{hstepx}\ \isaconst{gzE}{\isacharparenright}{\kern0pt}\ {\isacharparenleft}{\kern0pt}\isaconst{gzf{\isacharunderscore}{\kern0pt}ent}\ \isavar{gp}{\isacharparenright}{\kern0pt}\ \isaconst{gzEmp}\ \isaconst{gzPair}\ \isaconst{gzUni}\ \isaconst{gzPow}\ \isaconst{gzSep}\ \isaconst{gzRep}\ \isaconst{gzOmg}}%
}%
\SNIP{Hybrids-Paper-Statements:thm:gml-pib-gzf+1-0}{%
\isakeywordONE{thm}\isamarkupfalse%
\ gml{\isacharunderscore}{\kern0pt}pib{\isacharunderscore}{\kern0pt}gzf%
\isanewline%
}%
\SNIP{Hybrids-Paper-Statements:thm:gml-pib-gzf+1-1}{%
\isa{\isaconst{gml{\isacharunderscore}{\kern0pt}pib}\ \isaconst{gzS}\ \isaconst{gzEq}\ \isaconst{gzMem}\ \isaconst{gzAll}\ {\isacharparenleft}{\kern0pt}\isaconst{wftx}\ \isaconst{gzE}{\isacharparenright}{\kern0pt}\ {\isacharparenleft}{\kern0pt}\isaconst{hstepx}\ \isaconst{gzE}{\isacharparenright}{\kern0pt}\ {\isacharparenleft}{\kern0pt}\isaconst{gzf{\isacharunderscore}{\kern0pt}ent}\ \isavar{gp}{\isacharparenright}{\kern0pt}\ \isaconst{gzEmp}\ \isaconst{gzPair}\ \isaconst{gzUni}\ \isaconst{gzPow}\ \isaconst{gzSep}\ \isaconst{gzRep}}%
}%
\SNIP{Hybrids-Paper-Statements:thm:gml-u-01-ent+1-0}{%
\isakeywordONE{thm}\isamarkupfalse%
\ gml{\isacharunderscore}{\kern0pt}u{\isacharunderscore}{\kern0pt}{\isadigit{0}}{\isadigit{1}}{\isacharunderscore}{\kern0pt}ent%
\isanewline%
}%
\SNIP{Hybrids-Paper-Statements:thm:gml-u-01-ent+1-1}{%
\isa{{\isasymlbrakk}\isaconst{PInf}\ {\isasymin}\ \isavar{gp}{\isacharsemicolon}{\kern0pt}\ \isaconst{gml{\isacharunderscore}{\kern0pt}uder}\ {\isacharparenleft}{\kern0pt}\isaconst{gmluJElEq}\ {\isacharbrackleft}{\kern0pt}{\isacharbrackright}{\kern0pt}\ \isaconst{gmluZero}\ {\isacharparenleft}{\kern0pt}\isaconst{gmluSuc}\ \isaconst{gmluZero}{\isacharparenright}{\kern0pt}\ \isaconst{gmluNat}{\isacharparenright}{\kern0pt}{\isasymrbrakk}\ {\isasymLongrightarrow}\ \isaconst{gzf{\isacharunderscore}{\kern0pt}ent}\ \isavar{gp}\ {\isacharbraceleft}{\kern0pt}{\isacharbar}{\kern0pt}\isaconst{gzS}\ \isactrlbold v\isactrlsub {\isadigit{0}}{\isacharcomma}{\kern0pt}\ \isaconst{gml{\isacharunderscore}{\kern0pt}uZ}{\isacharbar}{\kern0pt}{\isacharbraceright}{\kern0pt}\ {\isacharparenleft}{\kern0pt}\isactrlbold {\isadigit{0}}\ \isactrlbold {\isacharequal}{\kern0pt}\ \isactrlbold {\isadigit{1}}{\isacharparenright}{\kern0pt}}%
}%
\SNIP{Hybrids-Paper-Statements:thm:gml-u-fin0-ent+1-0}{%
\isakeywordONE{thm}\isamarkupfalse%
\ gml{\isacharunderscore}{\kern0pt}u{\isacharunderscore}{\kern0pt}fin{\isadigit{0}}{\isacharunderscore}{\kern0pt}ent%
\isanewline%
}%
\SNIP{Hybrids-Paper-Statements:thm:gml-u-fin0-ent+1-1}{%
\isa{{\isasymlbrakk}\isaconst{PInf}\ {\isasymin}\ \isavar{gp}{\isacharsemicolon}{\kern0pt}\ \isaconst{gml{\isacharunderscore}{\kern0pt}uder}\ {\isacharparenleft}{\kern0pt}\isaconst{gmluJEl}\ {\isacharbrackleft}{\kern0pt}{\isacharbrackright}{\kern0pt}\ \isavar{c}\ {\isacharparenleft}{\kern0pt}\isaconst{gmluFin}\ {\isadigit{0}}{\isacharparenright}{\kern0pt}{\isacharparenright}{\kern0pt}{\isasymrbrakk}\ {\isasymLongrightarrow}\ \isaconst{gzf{\isacharunderscore}{\kern0pt}ent}\ \isavar{gp}\ {\isacharbraceleft}{\kern0pt}{\isacharbar}{\kern0pt}\isaconst{gzS}\ \isactrlbold v\isactrlsub {\isadigit{0}}{\isacharcomma}{\kern0pt}\ \isaconst{gml{\isacharunderscore}{\kern0pt}uZ}{\isacharbar}{\kern0pt}{\isacharbraceright}{\kern0pt}\ {\isacharparenleft}{\kern0pt}\isactrlbold {\isadigit{0}}\ \isactrlbold {\isacharequal}{\kern0pt}\ \isactrlbold {\isadigit{1}}{\isacharparenright}{\kern0pt}}%
}%
\SNIP{Hybrids-Paper-Statements:thm:gml-u-fin-fin0-ent+1-0}{%
\isakeywordONE{thm}\isamarkupfalse%
\ gml{\isacharunderscore}{\kern0pt}u{\isacharunderscore}{\kern0pt}fin{\isacharunderscore}{\kern0pt}fin{\isadigit{0}}{\isacharunderscore}{\kern0pt}ent%
\isanewline%
}%
\SNIP{Hybrids-Paper-Statements:thm:gml-u-fin-fin0-ent+1-1}{%
\isa{\isaconst{gml{\isacharunderscore}{\kern0pt}uder{\isacharunderscore}{\kern0pt}fin}\ {\isacharparenleft}{\kern0pt}\isaconst{gmluJEl}\ {\isacharbrackleft}{\kern0pt}{\isacharbrackright}{\kern0pt}\ \isavar{c}\ {\isacharparenleft}{\kern0pt}\isaconst{gmluFin}\ {\isadigit{0}}{\isacharparenright}{\kern0pt}{\isacharparenright}{\kern0pt}\ {\isasymLongrightarrow}\ \isaconst{gzf{\isacharunderscore}{\kern0pt}ent}\ \isavar{gp}\ {\isacharbraceleft}{\kern0pt}{\isacharbar}{\kern0pt}\isaconst{gzS}\ \isactrlbold v\isactrlsub {\isadigit{0}}{\isacharcomma}{\kern0pt}\ \isaconst{gml{\isacharunderscore}{\kern0pt}uZF}{\isacharbar}{\kern0pt}{\isacharbraceright}{\kern0pt}\ {\isacharparenleft}{\kern0pt}\isactrlbold {\isadigit{0}}\ \isactrlbold {\isacharequal}{\kern0pt}\ \isactrlbold {\isadigit{1}}{\isacharparenright}{\kern0pt}}%
}%
\SNIP{Hybrids-Paper-Statements:thm:gmt-gtg-open+1-0}{%
\isakeywordONE{thm}\isamarkupfalse%
\ gmt{\isacharunderscore}{\kern0pt}gtg{\isacharunderscore}{\kern0pt}open%
\isanewline%
}%
\SNIP{Hybrids-Paper-Statements:thm:gmt-gtg-open+1-1}{%
\isa{{\isasymlbrakk}\isaconst{PInf}\ {\isasymin}\ \isavar{gp}{\isacharsemicolon}{\kern0pt}\ {\isasymAnd}\isabound{{\isasymDelta}}\ \isabound{U}{\isachardot}{\kern0pt}\ \isaconst{gmt{\isacharunderscore}{\kern0pt}otow}\ \isaconst{gzS}\ \isaconst{gzEq}\ \isaconst{gzMem}\ \isaconst{gzAll}\ {\isacharparenleft}{\kern0pt}\isaconst{wftx}\ \isaconst{gzE}{\isacharparenright}{\kern0pt}\ {\isacharparenleft}{\kern0pt}\isaconst{hstepx}\ \isaconst{gzE}{\isacharparenright}{\kern0pt}\ {\isacharparenleft}{\kern0pt}\isaconst{gtg{\isacharunderscore}{\kern0pt}ent}\ \isavar{gp}\ {\isacharparenleft}{\kern0pt}\isaconst{TwN}\ \isavar{n}{\isacharparenright}{\kern0pt}{\isacharparenright}{\kern0pt}\ \isaconst{gzEmp}\ \isaconst{gzPair}\ \isaconst{gzUni}\ \isaconst{gzPow}\ \isaconst{gzSep}\ \isaconst{gzRep}\ \isaconst{gzOmg}\ \isavar{n}\ \isabound{U}\ \isabound{{\isasymDelta}}\ {\isasymLongrightarrow}\ \isaconst{gtg{\isacharunderscore}{\kern0pt}ent}\ \isavar{gp}\ {\isacharparenleft}{\kern0pt}\isaconst{TwN}\ \isavar{n}{\isacharparenright}{\kern0pt}\ \isabound{{\isasymDelta}}\ \isavar{G}{\isasymrbrakk}\ {\isasymLongrightarrow}\ \isaconst{gtg{\isacharunderscore}{\kern0pt}ent}\ \isavar{gp}\ {\isacharparenleft}{\kern0pt}\isaconst{TwN}\ \isavar{n}{\isacharparenright}{\kern0pt}\ {\isacharbraceleft}{\kern0pt}{\isacharbar}{\kern0pt}{\isacharbar}{\kern0pt}{\isacharbraceright}{\kern0pt}\ \isavar{G}}%
}%
\SNIP{Hybrids-Paper-Statements:thm:gmt-gtg-self-fin+1-0}{%
\isakeywordONE{thm}\isamarkupfalse%
\ gmt{\isacharunderscore}{\kern0pt}gtg{\isacharunderscore}{\kern0pt}self{\isacharunderscore}{\kern0pt}fin%
\isanewline%
}%
\SNIP{Hybrids-Paper-Statements:thm:gmt-gtg-self-fin+1-1}{%
\isa{\isaconst{gmt{\isacharunderscore}{\kern0pt}der{\isacharunderscore}{\kern0pt}fin}\ {\isacharparenleft}{\kern0pt}\isaconst{enat}\ \isavar{n}{\isacharparenright}{\kern0pt}\ {\isacharparenleft}{\kern0pt}\isaconst{gmtJEl}\ {\isacharbrackleft}{\kern0pt}{\isacharbrackright}{\kern0pt}\ {\isacharparenleft}{\kern0pt}\isaconst{gmtCU}\ \isavar{l}{\isacharparenright}{\kern0pt}\ {\isacharparenleft}{\kern0pt}\isaconst{gmtU}\ \isavar{l}{\isacharparenright}{\kern0pt}{\isacharparenright}{\kern0pt}\ {\isasymLongrightarrow}\ \isaconst{gtg{\isacharunderscore}{\kern0pt}ent}\ {\isacharbraceleft}{\kern0pt}{\isacharbraceright}{\kern0pt}\ {\isacharparenleft}{\kern0pt}\isaconst{TwN}\ \isavar{n}{\isacharparenright}{\kern0pt}\ {\isacharbraceleft}{\kern0pt}{\isacharbar}{\kern0pt}{\isacharbar}{\kern0pt}{\isacharbraceright}{\kern0pt}\ {\isacharparenleft}{\kern0pt}\isaconst{gset{\isacharunderscore}{\kern0pt}ops{\isachardot}{\kern0pt}sEx}\ \isaconst{gzAll}\ {\isacharparenleft}{\kern0pt}\isactrlbold {\isasymlambda}\isaconst{gzMem}\ \isactrlbold v\isactrlsub {\isadigit{0}}\ \isactrlbold v\isactrlsub {\isadigit{0}}{\isacharparenright}{\kern0pt}{\isacharparenright}{\kern0pt}}%
}%
\SNIP{Hybrids-Paper-Statements:thm:gpg-inf-ne0-neq-gzf-inf+1-0}{%
\isakeywordONE{thm}\isamarkupfalse%
\ gpg{\isacharunderscore}{\kern0pt}inf{\isacharunderscore}{\kern0pt}ne{\isadigit{0}}{\isacharunderscore}{\kern0pt}neq{\isacharunderscore}{\kern0pt}gzf{\isacharunderscore}{\kern0pt}inf%
\isanewline%
}%
\SNIP{Hybrids-Paper-Statements:thm:gpg-inf-ne0-neq-gzf-inf+1-1}{%
\isa{\isaconst{wfcW}\ {\isacharparenleft}{\kern0pt}\isaconst{wftx}\ \isaconst{gzE}{\isacharparenright}{\kern0pt}\ \isavar{{\isasymDelta}}\ {\isasymLongrightarrow}\ \isaconst{gzf{\isacharunderscore}{\kern0pt}ent}\ {\isacharbraceleft}{\kern0pt}\isaconst{PInf}{\isacharbraceright}{\kern0pt}\ \isavar{{\isasymDelta}}\ {\isacharparenleft}{\kern0pt}\isaconst{gzEq}\ {\isacharparenleft}{\kern0pt}\isaconst{gzSep}\ {\isacharparenleft}{\kern0pt}\isaconst{gml{\isacharunderscore}{\kern0pt}nat{\isachardot}{\kern0pt}gml{\isacharunderscore}{\kern0pt}N}\ \isaconst{gzMem}\ \isaconst{gzAll}\ \isaconst{gzEmp}\ \isaconst{gzPair}\ \isaconst{gzUni}\ \isaconst{gzPow}\ \isaconst{gzSep}\ \isaconst{gzOmg}{\isacharparenright}{\kern0pt}\ {\isacharparenleft}{\kern0pt}\isactrlbold {\isasymlambda}{\isacharparenleft}{\kern0pt}\isactrlbold {\isasymnot}\isaconst{gzEq}\ \isactrlbold v\isactrlsub {\isadigit{0}}\ \isaconst{gzEmp}{\isacharparenright}{\kern0pt}{\isacharparenright}{\kern0pt}{\isacharparenright}{\kern0pt}\ {\isacharparenleft}{\kern0pt}\isaconst{gml{\isacharunderscore}{\kern0pt}nat{\isachardot}{\kern0pt}gml{\isacharunderscore}{\kern0pt}N}\ \isaconst{gzMem}\ \isaconst{gzAll}\ \isaconst{gzEmp}\ \isaconst{gzPair}\ \isaconst{gzUni}\ \isaconst{gzPow}\ \isaconst{gzSep}\ \isaconst{gzOmg}{\isacharparenright}{\kern0pt}\ \isactrlbold B{\isacharparenright}{\kern0pt}\isasep\isanewline%
}%
\SNIP{Hybrids-Paper-Statements:thm:gpg-inf-ne0-neq-gzf-inf+1-2}{%
\isaconst{wfcW}\ {\isacharparenleft}{\kern0pt}\isaconst{wftx}\ \isaconst{gzE}{\isacharparenright}{\kern0pt}\ \isavar{{\isasymDelta}}\ {\isasymLongrightarrow}\ \isaconst{gzf{\isacharunderscore}{\kern0pt}ent}\ {\isacharbraceleft}{\kern0pt}\isaconst{PInf}{\isacharbraceright}{\kern0pt}\ \isavar{{\isasymDelta}}\ {\isacharparenleft}{\kern0pt}\isactrlbold {\isasymnot}\isaconst{gzEq}\ {\isacharparenleft}{\kern0pt}\isaconst{gzSep}\ {\isacharparenleft}{\kern0pt}\isaconst{gml{\isacharunderscore}{\kern0pt}nat{\isachardot}{\kern0pt}gml{\isacharunderscore}{\kern0pt}N}\ \isaconst{gzMem}\ \isaconst{gzAll}\ \isaconst{gzEmp}\ \isaconst{gzPair}\ \isaconst{gzUni}\ \isaconst{gzPow}\ \isaconst{gzSep}\ \isaconst{gzOmg}{\isacharparenright}{\kern0pt}\ {\isacharparenleft}{\kern0pt}\isactrlbold {\isasymlambda}{\isacharparenleft}{\kern0pt}\isactrlbold {\isasymnot}\isaconst{gzEq}\ \isactrlbold v\isactrlsub {\isadigit{0}}\ \isaconst{gzEmp}{\isacharparenright}{\kern0pt}{\isacharparenright}{\kern0pt}{\isacharparenright}{\kern0pt}\ {\isacharparenleft}{\kern0pt}\isaconst{gml{\isacharunderscore}{\kern0pt}nat{\isachardot}{\kern0pt}gml{\isacharunderscore}{\kern0pt}N}\ \isaconst{gzMem}\ \isaconst{gzAll}\ \isaconst{gzEmp}\ \isaconst{gzPair}\ \isaconst{gzUni}\ \isaconst{gzPow}\ \isaconst{gzSep}\ \isaconst{gzOmg}{\isacharparenright}{\kern0pt}{\isacharparenright}{\kern0pt}}%
}%
\SNIP{Hybrids-Paper-Statements:thm:gpg-inf-refl-eq-gzf-inf+1-0}{%
\isakeywordONE{thm}\isamarkupfalse%
\ gpg{\isacharunderscore}{\kern0pt}inf{\isacharunderscore}{\kern0pt}refl{\isacharunderscore}{\kern0pt}eq{\isacharunderscore}{\kern0pt}gzf{\isacharunderscore}{\kern0pt}inf%
\isanewline%
}%
\SNIP{Hybrids-Paper-Statements:thm:gpg-inf-refl-eq-gzf-inf+1-1}{%
\isa{\isaconst{wfcW}\ {\isacharparenleft}{\kern0pt}\isaconst{wftx}\ \isaconst{gzE}{\isacharparenright}{\kern0pt}\ \isavar{{\isasymDelta}}\ {\isasymLongrightarrow}\ \isaconst{gzf{\isacharunderscore}{\kern0pt}ent}\ {\isacharbraceleft}{\kern0pt}\isaconst{PInf}{\isacharbraceright}{\kern0pt}\ \isavar{{\isasymDelta}}\ {\isacharparenleft}{\kern0pt}\isaconst{gzEq}\ {\isacharparenleft}{\kern0pt}\isaconst{gzSep}\ {\isacharparenleft}{\kern0pt}\isaconst{gml{\isacharunderscore}{\kern0pt}nat{\isachardot}{\kern0pt}gml{\isacharunderscore}{\kern0pt}N}\ \isaconst{gzMem}\ \isaconst{gzAll}\ \isaconst{gzEmp}\ \isaconst{gzPair}\ \isaconst{gzUni}\ \isaconst{gzPow}\ \isaconst{gzSep}\ \isaconst{gzOmg}{\isacharparenright}{\kern0pt}\ {\isacharparenleft}{\kern0pt}\isactrlbold {\isasymlambda}\isaconst{gzEq}\ \isactrlbold v\isactrlsub {\isadigit{0}}\ \isactrlbold v\isactrlsub {\isadigit{0}}{\isacharparenright}{\kern0pt}{\isacharparenright}{\kern0pt}\ {\isacharparenleft}{\kern0pt}\isaconst{gml{\isacharunderscore}{\kern0pt}nat{\isachardot}{\kern0pt}gml{\isacharunderscore}{\kern0pt}N}\ \isaconst{gzMem}\ \isaconst{gzAll}\ \isaconst{gzEmp}\ \isaconst{gzPair}\ \isaconst{gzUni}\ \isaconst{gzPow}\ \isaconst{gzSep}\ \isaconst{gzOmg}{\isacharparenright}{\kern0pt}\ \isactrlbold B{\isacharparenright}{\kern0pt}\isasep\isanewline%
}%
\SNIP{Hybrids-Paper-Statements:thm:gpg-inf-refl-eq-gzf-inf+1-2}{%
\isaconst{wfcW}\ {\isacharparenleft}{\kern0pt}\isaconst{wftx}\ \isaconst{gzE}{\isacharparenright}{\kern0pt}\ \isavar{{\isasymDelta}}\ {\isasymLongrightarrow}\ \isaconst{gzf{\isacharunderscore}{\kern0pt}ent}\ {\isacharbraceleft}{\kern0pt}\isaconst{PInf}{\isacharbraceright}{\kern0pt}\ \isavar{{\isasymDelta}}\ {\isacharparenleft}{\kern0pt}\isaconst{gzEq}\ {\isacharparenleft}{\kern0pt}\isaconst{gzSep}\ {\isacharparenleft}{\kern0pt}\isaconst{gml{\isacharunderscore}{\kern0pt}nat{\isachardot}{\kern0pt}gml{\isacharunderscore}{\kern0pt}N}\ \isaconst{gzMem}\ \isaconst{gzAll}\ \isaconst{gzEmp}\ \isaconst{gzPair}\ \isaconst{gzUni}\ \isaconst{gzPow}\ \isaconst{gzSep}\ \isaconst{gzOmg}{\isacharparenright}{\kern0pt}\ {\isacharparenleft}{\kern0pt}\isactrlbold {\isasymlambda}\isaconst{gzEq}\ \isactrlbold v\isactrlsub {\isadigit{0}}\ \isactrlbold v\isactrlsub {\isadigit{0}}{\isacharparenright}{\kern0pt}{\isacharparenright}{\kern0pt}\ {\isacharparenleft}{\kern0pt}\isaconst{gml{\isacharunderscore}{\kern0pt}nat{\isachardot}{\kern0pt}gml{\isacharunderscore}{\kern0pt}N}\ \isaconst{gzMem}\ \isaconst{gzAll}\ \isaconst{gzEmp}\ \isaconst{gzPair}\ \isaconst{gzUni}\ \isaconst{gzPow}\ \isaconst{gzSep}\ \isaconst{gzOmg}{\isacharparenright}{\kern0pt}{\isacharparenright}{\kern0pt}}%
}%
\SNIP{Hybrids-Paper-Statements:thm:gtg-U-sub+1-0}{%
\isakeywordONE{thm}\isamarkupfalse%
\ gtg{\isacharunderscore}{\kern0pt}U{\isacharunderscore}{\kern0pt}sub%
\isanewline%
}%
\SNIP{Hybrids-Paper-Statements:thm:gtg-U-sub+1-1}{%
\isa{{\isasymlbrakk}\isaconst{gtg{\isacharunderscore}{\kern0pt}zv}\ {\isacharparenleft}{\kern0pt}{\isasymlambda}{\isacharunderscore}{\kern0pt}{\isachardot}{\kern0pt}\ \isaconst{True}{\isacharparenright}{\kern0pt}\ \isavar{m}\ \isavar{{\isasymeta}}\ \isaconst{gtg{\isacharunderscore}{\kern0pt}cUniv{\isadigit{0}}}{\isacharsemicolon}{\kern0pt}\ \isavar{m}\ \isavar{A}\ {\isacharparenleft}{\kern0pt}\isavar{{\isasymeta}}\ {\isadigit{0}}{\isacharparenright}{\kern0pt}{\isacharsemicolon}{\kern0pt}\ {\isasymAnd}\isabound{z}{\isachardot}{\kern0pt}\ \isavar{m}\ \isabound{z}\ \isavar{S}\ {\isasymLongrightarrow}\ \isavar{m}\ \isabound{z}\ \isavar{A}{\isasymrbrakk}\ {\isasymLongrightarrow}\ \isavar{m}\ \isavar{S}\ {\isacharparenleft}{\kern0pt}\isavar{{\isasymeta}}\ {\isadigit{0}}{\isacharparenright}{\kern0pt}}%
}%
\SNIP{Hybrids-Paper-Statements:thm:gtg-W-Az+1-0}{%
\isakeywordONE{thm}\isamarkupfalse%
\ gtg{\isacharunderscore}{\kern0pt}W{\isacharunderscore}{\kern0pt}Az%
\isanewline%
}%
\SNIP{Hybrids-Paper-Statements:thm:gtg-W-Az+1-1}{%
\isa{\isaconst{wftx}\ \isaconst{gzE}\ {\isacharparenleft}{\kern0pt}\isaconst{gset{\isacharunderscore}{\kern0pt}ops{\isachardot}{\kern0pt}gtg{\isacharunderscore}{\kern0pt}A}\ \isaconst{gzEq}\ \isaconst{gzMem}\ \isaconst{gzAll}{\isacharparenright}{\kern0pt}}%
}%
\SNIP{Hybrids-Paper-Statements:thm:gtg-W-Tz+1-0}{%
\isakeywordONE{thm}\isamarkupfalse%
\ gtg{\isacharunderscore}{\kern0pt}W{\isacharunderscore}{\kern0pt}Tz%
\isanewline%
}%
\SNIP{Hybrids-Paper-Statements:thm:gtg-W-Tz+1-1}{%
\isa{\isaconst{wftx}\ \isaconst{gzE}\ {\isacharparenleft}{\kern0pt}\isaconst{gset{\isacharunderscore}{\kern0pt}ops{\isachardot}{\kern0pt}gtg{\isacharunderscore}{\kern0pt}T}\ \isaconst{gzEq}\ \isaconst{gzMem}\ \isaconst{gzAll}\ \isavar{k}{\isacharparenright}{\kern0pt}}%
}%
\SNIP{Hybrids-Paper-Statements:thm:gtg-ax-lower+1-0}{%
\isakeywordONE{thm}\isamarkupfalse%
\ gtg{\isacharunderscore}{\kern0pt}ax{\isacharunderscore}{\kern0pt}lower%
\isanewline%
}%
\SNIP{Hybrids-Paper-Statements:thm:gtg-ax-lower+1-1}{%
\isa{{\isasymlbrakk}\isaconst{gtg{\isacharunderscore}{\kern0pt}le}\ \isavar{lv}\ \isavar{lv{\isacharprime}{\kern0pt}}{\isacharsemicolon}{\kern0pt}\ \isavar{a}\ {\isacharbar}{\kern0pt}{\isasymin}{\isacharbar}{\kern0pt}\ \isaconst{gtg{\isacharunderscore}{\kern0pt}ax}\ \isavar{lv}{\isasymrbrakk}\ {\isasymLongrightarrow}\ \isaconst{gzf{\isacharunderscore}{\kern0pt}ent}\ \isavar{gp}\ {\isacharparenleft}{\kern0pt}\isaconst{gtg{\isacharunderscore}{\kern0pt}ax}\ \isavar{lv{\isacharprime}{\kern0pt}}\ {\isacharbar}{\kern0pt}{\isasymunion}{\isacharbar}{\kern0pt}\ \isavar{{\isasymGamma}}{\isacharparenright}{\kern0pt}\ \isavar{a}}%
}%
\SNIP{Hybrids-Paper-Statements:thm:gtg-cl-ax+1-0}{%
\isakeywordONE{thm}\isamarkupfalse%
\ gtg{\isacharunderscore}{\kern0pt}cl{\isacharunderscore}{\kern0pt}ax%
\isanewline%
}%
\SNIP{Hybrids-Paper-Statements:thm:gtg-cl-ax+1-1}{%
\isa{\isaconst{gtg{\isacharunderscore}{\kern0pt}cl}\ {\isacharparenleft}{\kern0pt}\isaconst{wftx}\ \isaconst{gzE}{\isacharparenright}{\kern0pt}\ {\isacharparenleft}{\kern0pt}\isaconst{gtg{\isacharunderscore}{\kern0pt}ax}\ \isavar{lv}{\isacharparenright}{\kern0pt}}%
}%
\SNIP{Hybrids-Paper-Statements:thm:gtg-closed-Az+1-0}{%
\isakeywordONE{thm}\isamarkupfalse%
\ gtg{\isacharunderscore}{\kern0pt}closed{\isacharunderscore}{\kern0pt}Az%
\isanewline%
}%
\SNIP{Hybrids-Paper-Statements:thm:gtg-closed-Az+1-1}{%
\isa{\isaconst{Syntax{\isacharunderscore}{\kern0pt}Term{\isachardot}{\kern0pt}closed}\ {\isacharparenleft}{\kern0pt}\isaconst{gset{\isacharunderscore}{\kern0pt}ops{\isachardot}{\kern0pt}gtg{\isacharunderscore}{\kern0pt}A}\ \isaconst{gzEq}\ \isaconst{gzMem}\ \isaconst{gzAll}{\isacharparenright}{\kern0pt}}%
}%
\SNIP{Hybrids-Paper-Statements:thm:gtg-closed-Tz+1-0}{%
\isakeywordONE{thm}\isamarkupfalse%
\ gtg{\isacharunderscore}{\kern0pt}closed{\isacharunderscore}{\kern0pt}Tz%
\isanewline%
}%
\SNIP{Hybrids-Paper-Statements:thm:gtg-closed-Tz+1-1}{%
\isa{\isaconst{Syntax{\isacharunderscore}{\kern0pt}Term{\isachardot}{\kern0pt}closed}\ {\isacharparenleft}{\kern0pt}\isaconst{gset{\isacharunderscore}{\kern0pt}ops{\isachardot}{\kern0pt}gtg{\isacharunderscore}{\kern0pt}T}\ \isaconst{gzEq}\ \isaconst{gzMem}\ \isaconst{gzAll}\ \isavar{k}{\isacharparenright}{\kern0pt}}%
}%
\SNIP{Hybrids-Paper-Statements:thm:gtg-closed-cT+1-0}{%
\isakeywordONE{thm}\isamarkupfalse%
\ gtg{\isacharunderscore}{\kern0pt}closed{\isacharunderscore}{\kern0pt}cT%
\isanewline%
}%
\SNIP{Hybrids-Paper-Statements:thm:gtg-closed-cT+1-1}{%
\isa{\isaconst{Syntax{\isacharunderscore}{\kern0pt}Term{\isachardot}{\kern0pt}closed}\ {\isacharparenleft}{\kern0pt}\isaconst{gtg{\isacharunderscore}{\kern0pt}cT}\ \isavar{k}{\isacharparenright}{\kern0pt}}%
}%
\SNIP{Hybrids-Paper-Statements:thm:gtg-consistent-N-fin+1-0}{%
\isakeywordONE{thm}\isamarkupfalse%
\ gtg{\isacharunderscore}{\kern0pt}consistent{\isacharunderscore}{\kern0pt}N{\isacharunderscore}{\kern0pt}fin%
\isanewline%
}%
\SNIP{Hybrids-Paper-Statements:thm:gtg-consistent-N-fin+1-1}{%
\isa{{\isasymlbrakk}\isaconst{gtg{\isacharunderscore}{\kern0pt}modelN{\isacharunderscore}{\kern0pt}core}\ \isavar{mem}\ \isavar{memp}\ \isavar{mpair}\ \isavar{muni}\ \isavar{mpow}\ \isavar{mrep}\ \isavar{msep}\ \isavar{momg}\ \isavar{mch}\ \isavar{gzh}\ \isavar{gzv}\ \isavar{n}{\isacharsemicolon}{\kern0pt}\ \isaconst{PInf}\ {\isasymnotin}\ \isavar{gp}{\isasymrbrakk}\ {\isasymLongrightarrow}\ {\isasymnot}\ \isaconst{gtg{\isacharunderscore}{\kern0pt}ent}\ \isavar{gp}\ {\isacharparenleft}{\kern0pt}\isaconst{TwN}\ \isavar{n}{\isacharparenright}{\kern0pt}\ {\isacharbraceleft}{\kern0pt}{\isacharbar}{\kern0pt}{\isacharbar}{\kern0pt}{\isacharbraceright}{\kern0pt}\ {\isacharparenleft}{\kern0pt}\isactrlbold {\isadigit{0}}\ \isactrlbold {\isacharequal}{\kern0pt}\ \isactrlbold {\isadigit{1}}{\isacharparenright}{\kern0pt}}%
}%
\SNIP{Hybrids-Paper-Statements:thm:gtg-cz-zfa+1-0}{%
\isakeywordONE{thm}\isamarkupfalse%
\ gtg{\isacharunderscore}{\kern0pt}cz{\isacharunderscore}{\kern0pt}zfa%
\isanewline%
}%
\SNIP{Hybrids-Paper-Statements:thm:gtg-cz-zfa+1-1}{%
\isa{{\isasymlbrakk}\isaconst{PNind}\ {\isasymin}\ \isavar{gp}{\isacharsemicolon}{\kern0pt}\ \isaconst{PSati}\ {\isasymin}\ \isavar{gp}{\isasymrbrakk}\ {\isasymLongrightarrow}\ \isaconst{cz{\isacharunderscore}{\kern0pt}zfa}\ \isaconst{gzS}\ \isaconst{gzEq}\ \isaconst{gzMem}\ \isaconst{gzAll}\ {\isacharparenleft}{\kern0pt}\isaconst{wftx}\ \isaconst{gzE}{\isacharparenright}{\kern0pt}\ {\isacharparenleft}{\kern0pt}\isaconst{hstepx}\ \isaconst{gzE}{\isacharparenright}{\kern0pt}\ {\isacharparenleft}{\kern0pt}\isaconst{gtg{\isacharunderscore}{\kern0pt}ent}\ \isavar{gp}\ \isavar{lv}{\isacharparenright}{\kern0pt}\ \isaconst{gzPair}\ \isaconst{gzUni}\ \isaconst{gzSep}\ \isaconst{gzEmp}\ \isaconst{gzRep}\ \isaconst{gzPow}\ \isaconst{gzCh}}%
}%
\SNIP{Hybrids-Paper-Statements:thm:gtg-ent-T+1-0}{%
\isakeywordONE{thm}\isamarkupfalse%
\ gtg{\isacharunderscore}{\kern0pt}ent{\isacharunderscore}{\kern0pt}T%
\isanewline%
}%
\SNIP{Hybrids-Paper-Statements:thm:gtg-ent-T+1-1}{%
\isa{\isaconst{gtg{\isacharunderscore}{\kern0pt}ent}\ \isavar{gp}\ {\isacharparenleft}{\kern0pt}\isaconst{TwN}\ {\isacharparenleft}{\kern0pt}\isaconst{Suc}\ \isavar{n}{\isacharparenright}{\kern0pt}{\isacharparenright}{\kern0pt}\ \isavar{{\isasymGamma}}\ {\isacharparenleft}{\kern0pt}\isaconst{gset{\isacharunderscore}{\kern0pt}ops{\isachardot}{\kern0pt}gtg{\isacharunderscore}{\kern0pt}T}\ \isaconst{gzEq}\ \isaconst{gzMem}\ \isaconst{gzAll}\ \isavar{n}{\isacharparenright}{\kern0pt}}%
}%
\SNIP{Hybrids-Paper-Statements:thm:gtg-ent-tow-E+1-0}{%
\isakeywordONE{thm}\isamarkupfalse%
\ gtg{\isacharunderscore}{\kern0pt}ent{\isacharunderscore}{\kern0pt}tow{\isacharunderscore}{\kern0pt}E%
\isanewline%
}%
\SNIP{Hybrids-Paper-Statements:thm:gtg-ent-tow-E+1-1}{%
\isa{{\isasymlbrakk}\isaconst{wfcW}\ {\isacharparenleft}{\kern0pt}\isaconst{wftx}\ \isaconst{gzE}{\isacharparenright}{\kern0pt}\ \isavar{{\isasymGamma}}{\isacharsemicolon}{\kern0pt}\ {\isasymAnd}\isabound{{\isasymDelta}}\ \isabound{U}{\isachardot}{\kern0pt}\ {\isasymlbrakk}\isaconst{wfcW}\ {\isacharparenleft}{\kern0pt}\isaconst{wftx}\ \isaconst{gzE}{\isacharparenright}{\kern0pt}\ \isabound{{\isasymDelta}}{\isacharsemicolon}{\kern0pt}\ {\isasymAnd}\isabound{{\isasymphi}}{\isachardot}{\kern0pt}\ \isaconst{gtg{\isacharunderscore}{\kern0pt}ent}\ \isavar{gp}\ {\isacharparenleft}{\kern0pt}\isaconst{TwN}\ {\isacharparenleft}{\kern0pt}\isaconst{Suc}\ \isavar{n}{\isacharparenright}{\kern0pt}{\isacharparenright}{\kern0pt}\ \isavar{{\isasymGamma}}\ \isabound{{\isasymphi}}\ {\isasymLongrightarrow}\ \isaconst{gtg{\isacharunderscore}{\kern0pt}ent}\ \isavar{gp}\ {\isacharparenleft}{\kern0pt}\isaconst{TwN}\ {\isacharparenleft}{\kern0pt}\isaconst{Suc}\ \isavar{n}{\isacharparenright}{\kern0pt}{\isacharparenright}{\kern0pt}\ \isabound{{\isasymDelta}}\ \isabound{{\isasymphi}}{\isacharsemicolon}{\kern0pt}\ {\isasymforall}\isabound{i}{\isasymle}\isavar{n}{\isachardot}{\kern0pt}\ \isaconst{gtg{\isacharunderscore}{\kern0pt}ent}\ \isavar{gp}\ {\isacharparenleft}{\kern0pt}\isaconst{TwN}\ {\isacharparenleft}{\kern0pt}\isaconst{Suc}\ \isavar{n}{\isacharparenright}{\kern0pt}{\isacharparenright}{\kern0pt}\ \isabound{{\isasymDelta}}\ {\isacharparenleft}{\kern0pt}\isaconst{gzS}\ {\isacharparenleft}{\kern0pt}\isabound{U}\ \isabound{i}{\isacharparenright}{\kern0pt}{\isacharparenright}{\kern0pt}{\isacharsemicolon}{\kern0pt}\ {\isasymforall}\isabound{i}{\isasymle}\isavar{n}{\isachardot}{\kern0pt}\ \isaconst{gtg{\isacharunderscore}{\kern0pt}ent}\ \isavar{gp}\ {\isacharparenleft}{\kern0pt}\isaconst{TwN}\ {\isacharparenleft}{\kern0pt}\isaconst{Suc}\ \isavar{n}{\isacharparenright}{\kern0pt}{\isacharparenright}{\kern0pt}\ \isabound{{\isasymDelta}}\ {\isacharparenleft}{\kern0pt}\isaconst{gset{\isacharunderscore}{\kern0pt}ops{\isachardot}{\kern0pt}gml{\isacharunderscore}{\kern0pt}Univ{\isadigit{0}}}\ \isaconst{gzEq}\ \isaconst{gzMem}\ \isaconst{gzAll}\ {\isacharparenleft}{\kern0pt}\isabound{U}\ \isabound{i}{\isacharparenright}{\kern0pt}{\isacharparenright}{\kern0pt}{\isacharsemicolon}{\kern0pt}\ {\isasymforall}\isabound{i}{\isacharless}{\kern0pt}\isavar{n}{\isachardot}{\kern0pt}\ \isaconst{gtg{\isacharunderscore}{\kern0pt}ent}\ \isavar{gp}\ {\isacharparenleft}{\kern0pt}\isaconst{TwN}\ {\isacharparenleft}{\kern0pt}\isaconst{Suc}\ \isavar{n}{\isacharparenright}{\kern0pt}{\isacharparenright}{\kern0pt}\ \isabound{{\isasymDelta}}\ {\isacharparenleft}{\kern0pt}\isaconst{gzMem}\ {\isacharparenleft}{\kern0pt}\isabound{U}\ \isabound{i}{\isacharparenright}{\kern0pt}\ {\isacharparenleft}{\kern0pt}\isabound{U}\ {\isacharparenleft}{\kern0pt}\isaconst{Suc}\ \isabound{i}{\isacharparenright}{\kern0pt}{\isacharparenright}{\kern0pt}{\isacharparenright}{\kern0pt}{\isasymrbrakk}\ {\isasymLongrightarrow}\ \isaconst{gtg{\isacharunderscore}{\kern0pt}ent}\ \isavar{gp}\ {\isacharparenleft}{\kern0pt}\isaconst{TwN}\ {\isacharparenleft}{\kern0pt}\isaconst{Suc}\ \isavar{n}{\isacharparenright}{\kern0pt}{\isacharparenright}{\kern0pt}\ \isabound{{\isasymDelta}}\ \isavar{G}{\isasymrbrakk}\ {\isasymLongrightarrow}\ \isaconst{gtg{\isacharunderscore}{\kern0pt}ent}\ \isavar{gp}\ {\isacharparenleft}{\kern0pt}\isaconst{TwN}\ {\isacharparenleft}{\kern0pt}\isaconst{Suc}\ \isavar{n}{\isacharparenright}{\kern0pt}{\isacharparenright}{\kern0pt}\ \isavar{{\isasymGamma}}\ \isavar{G}}%
}%
\SNIP{Hybrids-Paper-Statements:thm:gtg-ent-zf-inf+1-0}{%
\isakeywordONE{thm}\isamarkupfalse%
\ gtg{\isacharunderscore}{\kern0pt}ent{\isacharunderscore}{\kern0pt}zf{\isacharunderscore}{\kern0pt}inf%
\isanewline%
}%
\SNIP{Hybrids-Paper-Statements:thm:gtg-ent-zf-inf+1-1}{%
\isa{{\isasymlbrakk}\isavar{lv}\ {\isasymnoteq}\ \isaconst{TwN}\ {\isadigit{0}}{\isacharsemicolon}{\kern0pt}\ \isaconst{wfcW}\ {\isacharparenleft}{\kern0pt}\isaconst{wftx}\ \isaconst{gzE}{\isacharparenright}{\kern0pt}\ \isavar{{\isasymGamma}}{\isasymrbrakk}\ {\isasymLongrightarrow}\ \isaconst{gtg{\isacharunderscore}{\kern0pt}ent}\ \isavar{gp}\ \isavar{lv}\ \isavar{{\isasymGamma}}\ {\isacharparenleft}{\kern0pt}\isaconst{gset{\isacharunderscore}{\kern0pt}ops{\isachardot}{\kern0pt}gz{\isacharunderscore}{\kern0pt}tr}\ \isaconst{gzEq}\ \isaconst{gzMem}\ \isaconst{gzAll}\ {\isacharparenleft}{\kern0pt}\isaconst{zf{\isacharunderscore}{\kern0pt}syntax{\isachardot}{\kern0pt}zf{\isacharunderscore}{\kern0pt}inf}\ {\isasymlbrace}\isaconst{roNot}{\isasymrbrace}\ {\isasymlbrace}\isaconst{roOr}{\isasymrbrace}\ {\isasymlbrace}\isaconst{roEq}{\isasymrbrace}\ {\isadigit{1}}{\isadigit{0}}\ {\isadigit{1}}{\isadigit{1}}{\isacharparenright}{\kern0pt}{\isacharparenright}{\kern0pt}}%
}%
\SNIP{Hybrids-Paper-Statements:thm:gtg-found+1-0}{%
\isakeywordONE{thm}\isamarkupfalse%
\ gtg{\isacharunderscore}{\kern0pt}found%
\isanewline%
}%
\SNIP{Hybrids-Paper-Statements:thm:gtg-found+1-1}{%
\isa{\isaconst{PFound}\ {\isasymin}\ \isavar{gp}\ {\isasymLongrightarrow}\ \isaconst{gsetW{\isacharunderscore}{\kern0pt}found}\ \isaconst{gzS}\ \isaconst{gzEq}\ \isaconst{gzMem}\ \isaconst{gzAll}\ {\isacharparenleft}{\kern0pt}\isaconst{wftx}\ \isaconst{gzE}{\isacharparenright}{\kern0pt}\ {\isacharparenleft}{\kern0pt}\isaconst{hstepx}\ \isaconst{gzE}{\isacharparenright}{\kern0pt}\ {\isacharparenleft}{\kern0pt}\isaconst{gtg{\isacharunderscore}{\kern0pt}ent}\ \isavar{gp}\ \isavar{lv}{\isacharparenright}{\kern0pt}}%
}%
\SNIP{Hybrids-Paper-Statements:thm:gtg-gcalc-sig+1-0}{%
\isakeywordONE{thm}\isamarkupfalse%
\ gtg{\isacharunderscore}{\kern0pt}gcalc{\isacharunderscore}{\kern0pt}sig%
\isanewline%
}%
\SNIP{Hybrids-Paper-Statements:thm:gtg-gcalc-sig+1-1}{%
\isa{\isaconst{gcalc{\isacharunderscore}{\kern0pt}sig}\ {\isacharparenleft}{\kern0pt}\isaconst{wftx}\ \isaconst{gzE}{\isacharparenright}{\kern0pt}\ {\isacharparenleft}{\kern0pt}\isaconst{hstepx}\ \isaconst{gzE}{\isacharparenright}{\kern0pt}\ {\isacharparenleft}{\kern0pt}\isaconst{gtg{\isacharunderscore}{\kern0pt}ent}\ \isavar{gp}\ \isavar{lv}{\isacharparenright}{\kern0pt}}%
}%
\SNIP{Hybrids-Paper-Statements:thm:gtg-gsetW+1-0}{%
\isakeywordONE{thm}\isamarkupfalse%
\ gtg{\isacharunderscore}{\kern0pt}gsetW%
\isanewline%
}%
\SNIP{Hybrids-Paper-Statements:thm:gtg-gsetW+1-1}{%
\isa{\isaconst{gsetW}\ \isaconst{gzS}\ \isaconst{gzEq}\ \isaconst{gzMem}\ \isaconst{gzAll}\ {\isacharparenleft}{\kern0pt}\isaconst{wftx}\ \isaconst{gzE}{\isacharparenright}{\kern0pt}\ {\isacharparenleft}{\kern0pt}\isaconst{hstepx}\ \isaconst{gzE}{\isacharparenright}{\kern0pt}\ {\isacharparenleft}{\kern0pt}\isaconst{gtg{\isacharunderscore}{\kern0pt}ent}\ \isavar{gp}\ \isavar{lv}{\isacharparenright}{\kern0pt}}%
}%
\SNIP{Hybrids-Paper-Statements:thm:gtg-gzfW+1-0}{%
\isakeywordONE{thm}\isamarkupfalse%
\ gtg{\isacharunderscore}{\kern0pt}gzfW%
\isanewline%
}%
\SNIP{Hybrids-Paper-Statements:thm:gtg-gzfW+1-1}{%
\isa{{\isasymlbrakk}\isaconst{PSati}\ {\isasymin}\ \isavar{gp}{\isacharsemicolon}{\kern0pt}\ \isaconst{PInf}\ {\isasymin}\ \isavar{gp}{\isasymrbrakk}\ {\isasymLongrightarrow}\ \isaconst{gzfW}\ \isaconst{gzS}\ \isaconst{gzEq}\ \isaconst{gzMem}\ \isaconst{gzAll}\ {\isacharparenleft}{\kern0pt}\isaconst{wftx}\ \isaconst{gzE}{\isacharparenright}{\kern0pt}\ {\isacharparenleft}{\kern0pt}\isaconst{hstepx}\ \isaconst{gzE}{\isacharparenright}{\kern0pt}\ {\isacharparenleft}{\kern0pt}\isaconst{gtg{\isacharunderscore}{\kern0pt}ent}\ \isavar{gp}\ \isavar{lv}{\isacharparenright}{\kern0pt}\ \isaconst{gzEmp}\ \isaconst{gzPair}\ \isaconst{gzUni}\ \isaconst{gzPow}\ \isaconst{gzSep}\ \isaconst{gzRep}\ \isaconst{gzCh}\ \isaconst{gzOmg}}%
}%
\SNIP{Hybrids-Paper-Statements:thm:gtg-gzf-cut-fset+1-0}{%
\isakeywordONE{thm}\isamarkupfalse%
\ gtg{\isacharunderscore}{\kern0pt}gzf{\isacharunderscore}{\kern0pt}cut{\isacharunderscore}{\kern0pt}fset%
\isanewline%
}%
\SNIP{Hybrids-Paper-Statements:thm:gtg-gzf-cut-fset+1-1}{%
\isa{{\isasymlbrakk}\isaconst{gzf{\isacharunderscore}{\kern0pt}ent}\ \isavar{gp}\ {\isacharparenleft}{\kern0pt}\isavar{{\isasymDelta}}\ {\isacharbar}{\kern0pt}{\isasymunion}{\isacharbar}{\kern0pt}\ \isavar{{\isasymGamma}}{\isacharparenright}{\kern0pt}\ \isavar{c}{\isacharsemicolon}{\kern0pt}\ {\isasymAnd}\isabound{h}{\isachardot}{\kern0pt}\ \isabound{h}\ {\isacharbar}{\kern0pt}{\isasymin}{\isacharbar}{\kern0pt}\ \isavar{{\isasymDelta}}\ {\isasymLongrightarrow}\ \isaconst{gzf{\isacharunderscore}{\kern0pt}ent}\ \isavar{gp}\ \isavar{{\isasymGamma}}\ \isabound{h}{\isasymrbrakk}\ {\isasymLongrightarrow}\ \isaconst{gzf{\isacharunderscore}{\kern0pt}ent}\ \isavar{gp}\ \isavar{{\isasymGamma}}\ \isavar{c}}%
}%
\SNIP{Hybrids-Paper-Statements:thm:gtg-gzf-union-wk+1-0}{%
\isakeywordONE{thm}\isamarkupfalse%
\ gtg{\isacharunderscore}{\kern0pt}gzf{\isacharunderscore}{\kern0pt}union{\isacharunderscore}{\kern0pt}wk%
\isanewline%
}%
\SNIP{Hybrids-Paper-Statements:thm:gtg-gzf-union-wk+1-1}{%
\isa{\isaconst{gzf{\isacharunderscore}{\kern0pt}ent}\ \isavar{gp}\ \isavar{{\isasymGamma}}\ \isavar{c}\ {\isasymLongrightarrow}\ \isaconst{gzf{\isacharunderscore}{\kern0pt}ent}\ \isavar{gp}\ {\isacharparenleft}{\kern0pt}\isavar{{\isasymDelta}}\ {\isacharbar}{\kern0pt}{\isasymunion}{\isacharbar}{\kern0pt}\ \isavar{{\isasymGamma}}{\isacharparenright}{\kern0pt}\ \isavar{c}}%
}%
\SNIP{Hybrids-Paper-Statements:thm:gtg-inf+1-0}{%
\isakeywordONE{thm}\isamarkupfalse%
\ gtg{\isacharunderscore}{\kern0pt}inf%
\isanewline%
}%
\SNIP{Hybrids-Paper-Statements:thm:gtg-inf+1-1}{%
\isa{\isaconst{PInf}\ {\isasymin}\ \isavar{gp}\ {\isasymLongrightarrow}\ \isaconst{gsetW{\isacharunderscore}{\kern0pt}inf}\ \isaconst{gzS}\ \isaconst{gzEq}\ \isaconst{gzMem}\ \isaconst{gzAll}\ {\isacharparenleft}{\kern0pt}\isaconst{wftx}\ \isaconst{gzE}{\isacharparenright}{\kern0pt}\ {\isacharparenleft}{\kern0pt}\isaconst{hstepx}\ \isaconst{gzE}{\isacharparenright}{\kern0pt}\ {\isacharparenleft}{\kern0pt}\isaconst{gtg{\isacharunderscore}{\kern0pt}ent}\ \isavar{gp}\ \isavar{lv}{\isacharparenright}{\kern0pt}\ \isaconst{gzEmp}\ \isaconst{gzPair}\ \isaconst{gzUni}\ \isaconst{gzOmg}}%
}%
\SNIP{Hybrids-Paper-Statements:thm:gtg-nind+1-0}{%
\isakeywordONE{thm}\isamarkupfalse%
\ gtg{\isacharunderscore}{\kern0pt}nind%
\isanewline%
}%
\SNIP{Hybrids-Paper-Statements:thm:gtg-nind+1-1}{%
\isa{\isaconst{PNind}\ {\isasymin}\ \isavar{gp}\ {\isasymLongrightarrow}\ \isaconst{gcalc{\isacharunderscore}{\kern0pt}sig{\isacharunderscore}{\kern0pt}nind}\ {\isacharparenleft}{\kern0pt}\isaconst{wftx}\ \isaconst{gzE}{\isacharparenright}{\kern0pt}\ {\isacharparenleft}{\kern0pt}\isaconst{hstepx}\ \isaconst{gzE}{\isacharparenright}{\kern0pt}\ {\isacharparenleft}{\kern0pt}\isaconst{gtg{\isacharunderscore}{\kern0pt}ent}\ \isavar{gp}\ \isavar{lv}{\isacharparenright}{\kern0pt}}%
}%
\SNIP{Hybrids-Paper-Statements:thm:gtg-pib+1-0}{%
\isakeywordONE{thm}\isamarkupfalse%
\ gtg{\isacharunderscore}{\kern0pt}pib%
\isanewline%
}%
\SNIP{Hybrids-Paper-Statements:thm:gtg-pib+1-1}{%
\isa{\isaconst{gml{\isacharunderscore}{\kern0pt}pib}\ \isaconst{gzS}\ \isaconst{gzEq}\ \isaconst{gzMem}\ \isaconst{gzAll}\ {\isacharparenleft}{\kern0pt}\isaconst{wftx}\ \isaconst{gzE}{\isacharparenright}{\kern0pt}\ {\isacharparenleft}{\kern0pt}\isaconst{hstepx}\ \isaconst{gzE}{\isacharparenright}{\kern0pt}\ {\isacharparenleft}{\kern0pt}\isaconst{gtg{\isacharunderscore}{\kern0pt}ent}\ \isavar{gp}\ \isavar{lv}{\isacharparenright}{\kern0pt}\ \isaconst{gzEmp}\ \isaconst{gzPair}\ \isaconst{gzUni}\ \isaconst{gzPow}\ \isaconst{gzSep}\ \isaconst{gzRep}}%
}%
\SNIP{Hybrids-Paper-Statements:thm:gtg-pibC-ent+1-0}{%
\isakeywordONE{thm}\isamarkupfalse%
\ gtg{\isacharunderscore}{\kern0pt}pibC{\isacharunderscore}{\kern0pt}ent%
\isanewline%
}%
\SNIP{Hybrids-Paper-Statements:thm:gtg-pibC-ent+1-1}{%
\isa{\isaconst{gtg{\isacharunderscore}{\kern0pt}pibC}\ \isaconst{gzS}\ \isaconst{gzEq}\ \isaconst{gzMem}\ \isaconst{gzAll}\ {\isacharparenleft}{\kern0pt}\isaconst{wftx}\ \isaconst{gzE}{\isacharparenright}{\kern0pt}\ {\isacharparenleft}{\kern0pt}\isaconst{hstepx}\ \isaconst{gzE}{\isacharparenright}{\kern0pt}\ {\isacharparenleft}{\kern0pt}\isaconst{gtg{\isacharunderscore}{\kern0pt}ent}\ \isavar{gp}\ \isavar{lv}{\isacharparenright}{\kern0pt}\ \isaconst{gzEmp}\ \isaconst{gzPair}\ \isaconst{gzUni}\ \isaconst{gzPow}\ \isaconst{gzSep}\ \isaconst{gzRep}\ \isaconst{gzCh}}%
}%
\SNIP{Hybrids-Paper-Statements:thm:gtg-pure0-closed+1-0}{%
\isakeywordONE{thm}\isamarkupfalse%
\ gtg{\isacharunderscore}{\kern0pt}pure{\isadigit{0}}{\isacharunderscore}{\kern0pt}closed%
\isanewline%
}%
\SNIP{Hybrids-Paper-Statements:thm:gtg-pure0-closed+1-1}{%
\isa{\isaconst{gset{\isacharunderscore}{\kern0pt}ops{\isachardot}{\kern0pt}pure{\isacharunderscore}{\kern0pt}fm}\ \isaconst{gzEq}\ \isaconst{gzMem}\ \isaconst{gzAll}\ {\isadigit{0}}\ \isavar{{\isasymphi}}\ {\isasymLongrightarrow}\ \isaconst{Syntax{\isacharunderscore}{\kern0pt}Term{\isachardot}{\kern0pt}closed}\ \isavar{{\isasymphi}}}%
}%
\SNIP{Hybrids-Paper-Statements:thm:gtg-recs+1-0}{%
\isakeywordONE{thm}\isamarkupfalse%
\ gtg{\isacharunderscore}{\kern0pt}recs%
\isanewline%
}%
\SNIP{Hybrids-Paper-Statements:thm:gtg-recs+1-1}{%
\isa{\isaconst{PRecS}\ {\isasymin}\ \isavar{gp}\ {\isasymLongrightarrow}\ \isaconst{gsetW{\isacharunderscore}{\kern0pt}recs}\ \isaconst{gzS}\ \isaconst{gzEq}\ \isaconst{gzMem}\ \isaconst{gzAll}\ {\isacharparenleft}{\kern0pt}\isaconst{wftx}\ \isaconst{gzE}{\isacharparenright}{\kern0pt}\ {\isacharparenleft}{\kern0pt}\isaconst{hstepx}\ \isaconst{gzE}{\isacharparenright}{\kern0pt}\ {\isacharparenleft}{\kern0pt}\isaconst{gtg{\isacharunderscore}{\kern0pt}ent}\ \isavar{gp}\ \isavar{lv}{\isacharparenright}{\kern0pt}}%
}%
\SNIP{Hybrids-Paper-Statements:thm:gtg-rep-shape+1-0}{%
\isakeywordONE{thm}\isamarkupfalse%
\ gtg{\isacharunderscore}{\kern0pt}rep{\isacharunderscore}{\kern0pt}shape%
\isanewline%
}%
\SNIP{Hybrids-Paper-Statements:thm:gtg-rep-shape+1-1}{%
\isa{\isaconst{zf{\isacharunderscore}{\kern0pt}syntax{\isachardot}{\kern0pt}zf{\isacharunderscore}{\kern0pt}rep}\ {\isasymlbrace}\isaconst{roNot}{\isasymrbrace}\ {\isasymlbrace}\isaconst{roOr}{\isasymrbrace}\ {\isasymlbrace}\isaconst{roEq}{\isasymrbrace}\ {\isadigit{1}}{\isadigit{0}}\ {\isadigit{1}}{\isadigit{1}}\ \isavar{{\isasymphi}}\ {\isacharequal}{\kern0pt}\ \isaconst{trm{\isacharunderscore}{\kern0pt}all{\isacharunderscore}{\kern0pt}prim{\isachardot}{\kern0pt}trmAll}\ {\isadigit{1}}{\isadigit{1}}\ {\isacharparenleft}{\kern0pt}\isaconst{trm{\isacharunderscore}{\kern0pt}all{\isacharunderscore}{\kern0pt}prim{\isachardot}{\kern0pt}trmAll}\ {\isadigit{1}}{\isadigit{1}}\ {\isacharparenleft}{\kern0pt}\isaconst{trm{\isacharunderscore}{\kern0pt}all{\isacharunderscore}{\kern0pt}prim{\isachardot}{\kern0pt}trmAll}\ {\isadigit{1}}{\isadigit{1}}\ {\isacharparenleft}{\kern0pt}\isaconst{trm{\isacharunderscore}{\kern0pt}all{\isacharunderscore}{\kern0pt}prim{\isachardot}{\kern0pt}trmAll}\ {\isadigit{1}}{\isadigit{1}}\ {\isacharparenleft}{\kern0pt}\isaconst{trm{\isacharunderscore}{\kern0pt}rel{\isadigit{2}}{\isacharunderscore}{\kern0pt}prim{\isachardot}{\kern0pt}trmRel}\ {\isadigit{1}}{\isadigit{0}}\ {\isacharparenleft}{\kern0pt}\isaconst{trmVar}\ {\isadigit{2}}{\isacharparenright}{\kern0pt}\ {\isacharparenleft}{\kern0pt}\isaconst{trmVar}\ {\isadigit{3}}{\isacharparenright}{\kern0pt}\ \isactrlbold {\isasymand}\ \isaconst{zopen{\isadigit{2}}}\ {\isadigit{2}}\ {\isadigit{1}}\ {\isadigit{4}}\ \isavar{{\isasymphi}}\ \isactrlbold {\isasymand}\ \isaconst{zopen{\isadigit{2}}}\ {\isadigit{2}}\ {\isadigit{0}}\ {\isadigit{4}}\ \isavar{{\isasymphi}}\ \isactrlbold {\isasymlongrightarrow}\ \isaconst{trmVar}\ {\isadigit{1}}\ \isactrlbold {\isacharequal}{\kern0pt}\ \isactrlbold v\isactrlsub {\isadigit{0}}{\isacharparenright}{\kern0pt}{\isacharparenright}{\kern0pt}{\isacharparenright}{\kern0pt}\ \isactrlbold {\isasymlongrightarrow}\ \isactrlbold {\isasymnot}\isaconst{trm{\isacharunderscore}{\kern0pt}all{\isacharunderscore}{\kern0pt}prim{\isachardot}{\kern0pt}trmAll}\ {\isadigit{1}}{\isadigit{1}}\ {\isacharparenleft}{\kern0pt}\isactrlbold {\isasymnot}\isaconst{trm{\isacharunderscore}{\kern0pt}all{\isacharunderscore}{\kern0pt}prim{\isachardot}{\kern0pt}trmAll}\ {\isadigit{1}}{\isadigit{1}}\ {\isacharparenleft}{\kern0pt}\isaconst{trm{\isacharunderscore}{\kern0pt}rel{\isadigit{2}}{\isacharunderscore}{\kern0pt}prim{\isachardot}{\kern0pt}trmRel}\ {\isadigit{1}}{\isadigit{0}}\ \isactrlbold v\isactrlsub {\isadigit{0}}\ {\isacharparenleft}{\kern0pt}\isaconst{trmVar}\ {\isadigit{1}}{\isacharparenright}{\kern0pt}\ \isactrlbold {\isasymlongleftrightarrow}\ \isactrlbold {\isasymnot}\isaconst{trm{\isacharunderscore}{\kern0pt}all{\isacharunderscore}{\kern0pt}prim{\isachardot}{\kern0pt}trmAll}\ {\isadigit{1}}{\isadigit{1}}\ {\isacharparenleft}{\kern0pt}\isactrlbold {\isasymnot}{\isacharparenleft}{\kern0pt}\isaconst{trm{\isacharunderscore}{\kern0pt}rel{\isadigit{2}}{\isacharunderscore}{\kern0pt}prim{\isachardot}{\kern0pt}trmRel}\ {\isadigit{1}}{\isadigit{0}}\ \isactrlbold v\isactrlsub {\isadigit{0}}\ {\isacharparenleft}{\kern0pt}\isaconst{trmVar}\ {\isadigit{3}}{\isacharparenright}{\kern0pt}\ \isactrlbold {\isasymand}\ \isaconst{zopen{\isadigit{2}}}\ {\isadigit{0}}\ {\isadigit{1}}\ {\isadigit{4}}\ \isavar{{\isasymphi}}{\isacharparenright}{\kern0pt}{\isacharparenright}{\kern0pt}{\isacharparenright}{\kern0pt}{\isacharparenright}{\kern0pt}{\isacharparenright}{\kern0pt}}%
}%
\SNIP{Hybrids-Paper-Statements:thm:gtg-rz-zd0+1-0}{%
\isakeywordONE{thm}\isamarkupfalse%
\ gtg{\isacharunderscore}{\kern0pt}rz{\isacharunderscore}{\kern0pt}zd{\isadigit{0}}%
\isanewline%
}%
\SNIP{Hybrids-Paper-Statements:thm:gtg-rz-zd0+1-1}{%
\isa{\isaconst{zf{\isacharunderscore}{\kern0pt}syntax{\isachardot}{\kern0pt}zz{\isacharunderscore}{\kern0pt}zwf}\ {\isasymlbrace}\isaconst{roNot}{\isasymrbrace}\ {\isasymlbrace}\isaconst{roOr}{\isasymrbrace}\ {\isasymlbrace}\isaconst{roEq}{\isasymrbrace}\ {\isadigit{1}}{\isadigit{0}}\ {\isadigit{1}}{\isadigit{1}}\ \isavar{{\isasymphi}}\ {\isasymLongrightarrow}\ \isaconst{gtg{\isacharunderscore}{\kern0pt}zd{\isadigit{0}}}\ {\isacharparenleft}{\kern0pt}\isaconst{gtg{\isacharunderscore}{\kern0pt}rz}\ \isavar{k}\ \isavar{{\isasymphi}}{\isacharparenright}{\kern0pt}}%
}%
\SNIP{Hybrids-Paper-Statements:thm:gtg-sati+1-0}{%
\isakeywordONE{thm}\isamarkupfalse%
\ gtg{\isacharunderscore}{\kern0pt}sati%
\isanewline%
}%
\SNIP{Hybrids-Paper-Statements:thm:gtg-sati+1-1}{%
\isa{\isaconst{PSati}\ {\isasymin}\ \isavar{gp}\ {\isasymLongrightarrow}\ \isaconst{gsetW{\isacharunderscore}{\kern0pt}sati}\ \isaconst{gzS}\ \isaconst{gzEq}\ \isaconst{gzMem}\ \isaconst{gzAll}\ {\isacharparenleft}{\kern0pt}\isaconst{wftx}\ \isaconst{gzE}{\isacharparenright}{\kern0pt}\ {\isacharparenleft}{\kern0pt}\isaconst{hstepx}\ \isaconst{gzE}{\isacharparenright}{\kern0pt}\ {\isacharparenleft}{\kern0pt}\isaconst{gtg{\isacharunderscore}{\kern0pt}ent}\ \isavar{gp}\ \isavar{lv}{\isacharparenright}{\kern0pt}}%
}%
\SNIP{Hybrids-Paper-Statements:thm:gtg-tr-cAxA+1-0}{%
\isakeywordONE{thm}\isamarkupfalse%
\ gtg{\isacharunderscore}{\kern0pt}tr{\isacharunderscore}{\kern0pt}cAxA%
\isanewline%
}%
\SNIP{Hybrids-Paper-Statements:thm:gtg-tr-cAxA+1-1}{%
\isa{\isaconst{gset{\isacharunderscore}{\kern0pt}ops{\isachardot}{\kern0pt}gz{\isacharunderscore}{\kern0pt}tr}\ \isaconst{gzEq}\ \isaconst{gzMem}\ \isaconst{gzAll}\ \isaconst{gtg{\isacharunderscore}{\kern0pt}cAxA}\ {\isacharequal}{\kern0pt}\ \isaconst{gset{\isacharunderscore}{\kern0pt}ops{\isachardot}{\kern0pt}gtg{\isacharunderscore}{\kern0pt}A}\ \isaconst{gzEq}\ \isaconst{gzMem}\ \isaconst{gzAll}}%
}%
\SNIP{Hybrids-Paper-Statements:thm:gtg-tr-cT+1-0}{%
\isakeywordONE{thm}\isamarkupfalse%
\ gtg{\isacharunderscore}{\kern0pt}tr{\isacharunderscore}{\kern0pt}cT%
\isanewline%
}%
\SNIP{Hybrids-Paper-Statements:thm:gtg-tr-cT+1-1}{%
\isa{\isaconst{gset{\isacharunderscore}{\kern0pt}ops{\isachardot}{\kern0pt}gz{\isacharunderscore}{\kern0pt}tr}\ \isaconst{gzEq}\ \isaconst{gzMem}\ \isaconst{gzAll}\ {\isacharparenleft}{\kern0pt}\isaconst{gtg{\isacharunderscore}{\kern0pt}cT}\ \isavar{k}{\isacharparenright}{\kern0pt}\ {\isacharequal}{\kern0pt}\ \isaconst{gset{\isacharunderscore}{\kern0pt}ops{\isachardot}{\kern0pt}gtg{\isacharunderscore}{\kern0pt}T}\ \isaconst{gzEq}\ \isaconst{gzMem}\ \isaconst{gzAll}\ \isavar{k}}%
}%
\SNIP{Hybrids-Paper-Statements:thm:gtg-tr-cUniv0+1-0}{%
\isakeywordONE{thm}\isamarkupfalse%
\ gtg{\isacharunderscore}{\kern0pt}tr{\isacharunderscore}{\kern0pt}cUniv{\isadigit{0}}%
\isanewline%
}%
\SNIP{Hybrids-Paper-Statements:thm:gtg-tr-cUniv0+1-1}{%
\isa{\isaconst{gset{\isacharunderscore}{\kern0pt}ops{\isachardot}{\kern0pt}gz{\isacharunderscore}{\kern0pt}tr}\ \isaconst{gzEq}\ \isaconst{gzMem}\ \isaconst{gzAll}\ \isaconst{gtg{\isacharunderscore}{\kern0pt}cUniv{\isadigit{0}}}\ {\isacharequal}{\kern0pt}\ \isaconst{gml{\isacharunderscore}{\kern0pt}uZ}}%
}%
\SNIP{Hybrids-Paper-Statements:thm:gtg-wf-cAxA+1-0}{%
\isakeywordONE{thm}\isamarkupfalse%
\ gtg{\isacharunderscore}{\kern0pt}wf{\isacharunderscore}{\kern0pt}cAxA%
\isanewline%
}%
\SNIP{Hybrids-Paper-Statements:thm:gtg-wf-cAxA+1-1}{%
\isa{\isaconst{zf{\isacharunderscore}{\kern0pt}syntax{\isachardot}{\kern0pt}zz{\isacharunderscore}{\kern0pt}zwf}\ {\isasymlbrace}\isaconst{roNot}{\isasymrbrace}\ {\isasymlbrace}\isaconst{roOr}{\isasymrbrace}\ {\isasymlbrace}\isaconst{roEq}{\isasymrbrace}\ {\isadigit{1}}{\isadigit{0}}\ {\isadigit{1}}{\isadigit{1}}\ \isaconst{gtg{\isacharunderscore}{\kern0pt}cAxA}}%
}%
\SNIP{Hybrids-Paper-Statements:thm:gtg-wf-cT+1-0}{%
\isakeywordONE{thm}\isamarkupfalse%
\ gtg{\isacharunderscore}{\kern0pt}wf{\isacharunderscore}{\kern0pt}cT%
\isanewline%
}%
\SNIP{Hybrids-Paper-Statements:thm:gtg-wf-cT+1-1}{%
\isa{\isaconst{zf{\isacharunderscore}{\kern0pt}syntax{\isachardot}{\kern0pt}zz{\isacharunderscore}{\kern0pt}zwf}\ {\isasymlbrace}\isaconst{roNot}{\isasymrbrace}\ {\isasymlbrace}\isaconst{roOr}{\isasymrbrace}\ {\isasymlbrace}\isaconst{roEq}{\isasymrbrace}\ {\isadigit{1}}{\isadigit{0}}\ {\isadigit{1}}{\isadigit{1}}\ {\isacharparenleft}{\kern0pt}\isaconst{gtg{\isacharunderscore}{\kern0pt}cT}\ \isavar{k}{\isacharparenright}{\kern0pt}}%
}%
\SNIP{Hybrids-Paper-Statements:thm:gtg-zfax-closed+1-0}{%
\isakeywordONE{thm}\isamarkupfalse%
\ gtg{\isacharunderscore}{\kern0pt}zfax{\isacharunderscore}{\kern0pt}closed%
\isanewline%
}%
\SNIP{Hybrids-Paper-Statements:thm:gtg-zfax-closed+1-1}{%
\isa{\isaconst{gtg{\isacharunderscore}{\kern0pt}zfax}\ \isavar{ax}\ {\isasymLongrightarrow}\ \isaconst{Syntax{\isacharunderscore}{\kern0pt}Term{\isachardot}{\kern0pt}closed}\ \isavar{ax}}%
}%
\SNIP{Hybrids-Paper-Statements:thm:gtg-zv-cUnivF-D+1-0}{%
\isakeywordONE{thm}\isamarkupfalse%
\ gtg{\isacharunderscore}{\kern0pt}zv{\isacharunderscore}{\kern0pt}cUnivF{\isacharunderscore}{\kern0pt}D%
\isanewline%
}%
\SNIP{Hybrids-Paper-Statements:thm:gtg-zv-cUnivF-D+1-1}{%
\isa{\isaconst{gtg{\isacharunderscore}{\kern0pt}zv}\ {\isacharparenleft}{\kern0pt}{\isasymlambda}{\isacharunderscore}{\kern0pt}{\isachardot}{\kern0pt}\ \isaconst{True}{\isacharparenright}{\kern0pt}\ \isavar{m}\ \isavar{{\isasymeta}}\ \isaconst{gtg{\isacharunderscore}{\kern0pt}cUnivF}\ {\isasymLongrightarrow}\ {\isasymexists}\isabound{e}{\isachardot}{\kern0pt}\ \isavar{m}\ \isabound{e}\ {\isacharparenleft}{\kern0pt}\isavar{{\isasymeta}}\ {\isadigit{0}}{\isacharparenright}{\kern0pt}\ {\isasymand}\ {\isacharparenleft}{\kern0pt}{\isasymforall}\isabound{z}{\isachardot}{\kern0pt}\ {\isasymnot}\ \isavar{m}\ \isabound{z}\ \isabound{e}{\isacharparenright}{\kern0pt}\isasep\isanewline%
}%
\SNIP{Hybrids-Paper-Statements:thm:gtg-zv-cUnivF-D+1-2}{%
{\isasymlbrakk}\isaconst{gtg{\isacharunderscore}{\kern0pt}zv}\ {\isacharparenleft}{\kern0pt}{\isasymlambda}{\isacharunderscore}{\kern0pt}{\isachardot}{\kern0pt}\ \isaconst{True}{\isacharparenright}{\kern0pt}\ \isavar{m}\ \isavar{{\isasymeta}}\ \isaconst{gtg{\isacharunderscore}{\kern0pt}cUnivF}{\isacharsemicolon}{\kern0pt}\ \isavar{m}\ \isavar{x}\ {\isacharparenleft}{\kern0pt}\isavar{{\isasymeta}}\ {\isadigit{0}}{\isacharparenright}{\kern0pt}{\isasymrbrakk}\ {\isasymLongrightarrow}\ {\isasymexists}\isabound{p}{\isachardot}{\kern0pt}\ \isavar{m}\ \isabound{p}\ {\isacharparenleft}{\kern0pt}\isavar{{\isasymeta}}\ {\isadigit{0}}{\isacharparenright}{\kern0pt}\ {\isasymand}\ \isavar{m}\ \isavar{x}\ \isabound{p}}%
}%
\SNIP{Hybrids-Paper-Statements:thm:gtg-zv-cong+1-0}{%
\isakeywordONE{thm}\isamarkupfalse%
\ gtg{\isacharunderscore}{\kern0pt}zv{\isacharunderscore}{\kern0pt}cong%
\isanewline%
}%
\SNIP{Hybrids-Paper-Statements:thm:gtg-zv-cong+1-1}{%
\isa{{\isasymlbrakk}\isaconst{zf{\isacharunderscore}{\kern0pt}syntax{\isachardot}{\kern0pt}zz{\isacharunderscore}{\kern0pt}zwf}\ {\isasymlbrace}\isaconst{roNot}{\isasymrbrace}\ {\isasymlbrace}\isaconst{roOr}{\isasymrbrace}\ {\isasymlbrace}\isaconst{roEq}{\isasymrbrace}\ {\isadigit{1}}{\isadigit{0}}\ {\isadigit{1}}{\isadigit{1}}\ \isavar{{\isasymphi}}{\isacharsemicolon}{\kern0pt}\ {\isasymAnd}\isabound{i}{\isachardot}{\kern0pt}\ \isaconst{free}\ \isabound{i}\ \isavar{{\isasymphi}}\ {\isasymLongrightarrow}\ \isavar{{\isasymeta}}\ \isabound{i}\ {\isacharequal}{\kern0pt}\ \isavar{{\isasymeta}{\isacharprime}{\kern0pt}}\ \isabound{i}{\isasymrbrakk}\ {\isasymLongrightarrow}\ \isaconst{gtg{\isacharunderscore}{\kern0pt}zv}\ \isavar{P}\ \isavar{m}\ \isavar{{\isasymeta}}\ \isavar{{\isasymphi}}\ {\isacharequal}{\kern0pt}\ \isaconst{gtg{\isacharunderscore}{\kern0pt}zv}\ \isavar{P}\ \isavar{m}\ \isavar{{\isasymeta}{\isacharprime}{\kern0pt}}\ \isavar{{\isasymphi}}}%
}%
\SNIP{Hybrids-Paper-Statements:thm:gtg-zv-ext+1-0}{%
\isakeywordONE{thm}\isamarkupfalse%
\ gtg{\isacharunderscore}{\kern0pt}zv{\isacharunderscore}{\kern0pt}ext%
\isanewline%
}%
\SNIP{Hybrids-Paper-Statements:thm:gtg-zv-ext+1-1}{%
\isa{\isaconst{gtg{\isacharunderscore}{\kern0pt}zv}\ \isavar{P}\ \isavar{m}\ \isavar{{\isasymeta}}\ {\isacharparenleft}{\kern0pt}\isaconst{zf{\isacharunderscore}{\kern0pt}syntax{\isachardot}{\kern0pt}zf{\isacharunderscore}{\kern0pt}ext}\ {\isasymlbrace}\isaconst{roNot}{\isasymrbrace}\ {\isasymlbrace}\isaconst{roOr}{\isasymrbrace}\ {\isasymlbrace}\isaconst{roEq}{\isasymrbrace}\ {\isadigit{1}}{\isadigit{0}}\ {\isadigit{1}}{\isadigit{1}}{\isacharparenright}{\kern0pt}\ {\isacharequal}{\kern0pt}\ {\isacharparenleft}{\kern0pt}{\isasymforall}\isabound{x}{\isachardot}{\kern0pt}\ \isavar{P}\ \isabound{x}\ {\isasymlongrightarrow}\ {\isacharparenleft}{\kern0pt}{\isasymforall}\isabound{y}{\isachardot}{\kern0pt}\ \isavar{P}\ \isabound{y}\ {\isasymlongrightarrow}\ {\isacharparenleft}{\kern0pt}{\isasymforall}\isabound{z}{\isachardot}{\kern0pt}\ \isavar{P}\ \isabound{z}\ {\isasymlongrightarrow}\ \isavar{m}\ \isabound{z}\ \isabound{x}\ {\isacharequal}{\kern0pt}\ \isavar{m}\ \isabound{z}\ \isabound{y}{\isacharparenright}{\kern0pt}\ {\isasymlongrightarrow}\ \isabound{x}\ {\isacharequal}{\kern0pt}\ \isabound{y}{\isacharparenright}{\kern0pt}{\isacharparenright}{\kern0pt}}%
}%
\SNIP{Hybrids-Paper-Statements:thm:gtg-zv-p1-down+1-0}{%
\isakeywordONE{thm}\isamarkupfalse%
\ gtg{\isacharunderscore}{\kern0pt}zv{\isacharunderscore}{\kern0pt}p{\isadigit{1}}{\isacharunderscore}{\kern0pt}down%
\isanewline%
}%
\SNIP{Hybrids-Paper-Statements:thm:gtg-zv-p1-down+1-1}{%
\isa{{\isasymlbrakk}\isaconst{gtg{\isacharunderscore}{\kern0pt}zp{\isadigit{1}}}\ \isavar{{\isasymphi}}{\isacharsemicolon}{\kern0pt}\ {\isasymAnd}\isabound{x}\ \isabound{y}{\isachardot}{\kern0pt}\ {\isasymlbrakk}\isavar{m}\ \isabound{x}\ \isabound{y}{\isacharsemicolon}{\kern0pt}\ \isavar{m}\ \isabound{y}\ \isavar{u}{\isasymrbrakk}\ {\isasymLongrightarrow}\ \isavar{m}\ \isabound{x}\ \isavar{u}{\isacharsemicolon}{\kern0pt}\ {\isasymAnd}\isabound{i}{\isachardot}{\kern0pt}\ \isaconst{free}\ \isabound{i}\ \isavar{{\isasymphi}}\ {\isasymLongrightarrow}\ \isavar{m}\ {\isacharparenleft}{\kern0pt}\isavar{{\isasymeta}}\ \isabound{i}{\isacharparenright}{\kern0pt}\ \isavar{u}{\isacharsemicolon}{\kern0pt}\ \isaconst{gtg{\isacharunderscore}{\kern0pt}zv}\ \isavar{P}\ \isavar{m}\ \isavar{{\isasymeta}}\ \isavar{{\isasymphi}}{\isasymrbrakk}\ {\isasymLongrightarrow}\ \isaconst{gtg{\isacharunderscore}{\kern0pt}zv}\ {\isacharparenleft}{\kern0pt}{\isasymlambda}\isabound{z}{\isachardot}{\kern0pt}\ \isavar{P}\ \isabound{z}\ {\isasymand}\ \isavar{m}\ \isabound{z}\ \isavar{u}{\isacharparenright}{\kern0pt}\ \isavar{m}\ \isavar{{\isasymeta}}\ \isavar{{\isasymphi}}}%
}%
\SNIP{Hybrids-Paper-Statements:thm:gtg-zv-ren+1-0}{%
\isakeywordONE{thm}\isamarkupfalse%
\ gtg{\isacharunderscore}{\kern0pt}zv{\isacharunderscore}{\kern0pt}ren%
\isanewline%
}%
\SNIP{Hybrids-Paper-Statements:thm:gtg-zv-ren+1-1}{%
\isa{{\isasymlbrakk}\isaconst{zf{\isacharunderscore}{\kern0pt}syntax{\isachardot}{\kern0pt}zz{\isacharunderscore}{\kern0pt}zwf}\ {\isasymlbrace}\isaconst{roNot}{\isasymrbrace}\ {\isasymlbrace}\isaconst{roOr}{\isasymrbrace}\ {\isasymlbrace}\isaconst{roEq}{\isasymrbrace}\ {\isadigit{1}}{\isadigit{0}}\ {\isadigit{1}}{\isadigit{1}}\ \isavar{{\isasymphi}}{\isacharsemicolon}{\kern0pt}\ {\isasymAnd}\isabound{i}{\isachardot}{\kern0pt}\ \isavar{{\isasymtheta}}\ \isabound{i}\ {\isacharequal}{\kern0pt}\ \isaconst{trmVar}\ {\isacharparenleft}{\kern0pt}\isavar{f}\ \isabound{i}{\isacharparenright}{\kern0pt}{\isasymrbrakk}\ {\isasymLongrightarrow}\ \isaconst{gtg{\isacharunderscore}{\kern0pt}zv}\ \isavar{P}\ \isavar{m}\ \isavar{{\isasymeta}}\ {\isacharparenleft}{\kern0pt}\isavar{{\isasymtheta}}\ {\isasymdownharpoonleft}\ \isavar{{\isasymphi}}{\isacharparenright}{\kern0pt}\ {\isacharequal}{\kern0pt}\ \isaconst{gtg{\isacharunderscore}{\kern0pt}zv}\ \isavar{P}\ \isavar{m}\ {\isacharparenleft}{\kern0pt}\isavar{{\isasymeta}}\ {\isasymcirc}\ \isavar{f}{\isacharparenright}{\kern0pt}\ \isavar{{\isasymphi}}}%
}%
\SNIP{Hybrids-Paper-Statements:thm:gtg-zv-rep+1-0}{%
\isakeywordONE{thm}\isamarkupfalse%
\ gtg{\isacharunderscore}{\kern0pt}zv{\isacharunderscore}{\kern0pt}rep%
\isanewline%
}%
\SNIP{Hybrids-Paper-Statements:thm:gtg-zv-rep+1-1}{%
\isa{\isaconst{zf{\isacharunderscore}{\kern0pt}syntax{\isachardot}{\kern0pt}zz{\isacharunderscore}{\kern0pt}zwf}\ {\isasymlbrace}\isaconst{roNot}{\isasymrbrace}\ {\isasymlbrace}\isaconst{roOr}{\isasymrbrace}\ {\isasymlbrace}\isaconst{roEq}{\isasymrbrace}\ {\isadigit{1}}{\isadigit{0}}\ {\isadigit{1}}{\isadigit{1}}\ \isavar{{\isasymphi}}\ {\isasymLongrightarrow}\ \isaconst{gtg{\isacharunderscore}{\kern0pt}zv}\ \isavar{P}\ \isavar{m}\ \isavar{{\isasymeta}}\ {\isacharparenleft}{\kern0pt}\isaconst{zf{\isacharunderscore}{\kern0pt}syntax{\isachardot}{\kern0pt}zf{\isacharunderscore}{\kern0pt}rep}\ {\isasymlbrace}\isaconst{roNot}{\isasymrbrace}\ {\isasymlbrace}\isaconst{roOr}{\isasymrbrace}\ {\isasymlbrace}\isaconst{roEq}{\isasymrbrace}\ {\isadigit{1}}{\isadigit{0}}\ {\isadigit{1}}{\isadigit{1}}\ \isavar{{\isasymphi}}{\isacharparenright}{\kern0pt}\ {\isacharequal}{\kern0pt}\ {\isacharparenleft}{\kern0pt}{\isasymforall}\isabound{A}{\isachardot}{\kern0pt}\ \isavar{P}\ \isabound{A}\ {\isasymlongrightarrow}\ {\isacharparenleft}{\kern0pt}{\isasymforall}\isabound{x}{\isachardot}{\kern0pt}\ \isavar{P}\ \isabound{x}\ {\isasymlongrightarrow}\ {\isacharparenleft}{\kern0pt}{\isasymforall}\isabound{y}{\isachardot}{\kern0pt}\ \isavar{P}\ \isabound{y}\ {\isasymlongrightarrow}\ {\isacharparenleft}{\kern0pt}{\isasymforall}\isabound{z}{\isachardot}{\kern0pt}\ \isavar{P}\ \isabound{z}\ {\isasymlongrightarrow}\ \isavar{m}\ \isabound{x}\ \isabound{A}\ {\isasymand}\ \isaconst{gtg{\isacharunderscore}{\kern0pt}zv}\ \isavar{P}\ \isavar{m}\ {\isacharparenleft}{\kern0pt}\isaconst{case{\isacharunderscore}{\kern0pt}nat}\ \isabound{x}\ {\isacharparenleft}{\kern0pt}\isaconst{case{\isacharunderscore}{\kern0pt}nat}\ \isabound{y}\ \isavar{{\isasymeta}}{\isacharparenright}{\kern0pt}{\isacharparenright}{\kern0pt}\ \isavar{{\isasymphi}}\ {\isasymand}\ \isaconst{gtg{\isacharunderscore}{\kern0pt}zv}\ \isavar{P}\ \isavar{m}\ {\isacharparenleft}{\kern0pt}\isaconst{case{\isacharunderscore}{\kern0pt}nat}\ \isabound{x}\ {\isacharparenleft}{\kern0pt}\isaconst{case{\isacharunderscore}{\kern0pt}nat}\ \isabound{z}\ \isavar{{\isasymeta}}{\isacharparenright}{\kern0pt}{\isacharparenright}{\kern0pt}\ \isavar{{\isasymphi}}\ {\isasymlongrightarrow}\ \isabound{y}\ {\isacharequal}{\kern0pt}\ \isabound{z}{\isacharparenright}{\kern0pt}{\isacharparenright}{\kern0pt}{\isacharparenright}{\kern0pt}\ {\isasymlongrightarrow}\ {\isacharparenleft}{\kern0pt}{\isasymexists}\isabound{B}{\isachardot}{\kern0pt}\ \isavar{P}\ \isabound{B}\ {\isasymand}\ {\isacharparenleft}{\kern0pt}{\isasymforall}\isabound{w}{\isachardot}{\kern0pt}\ \isavar{P}\ \isabound{w}\ {\isasymlongrightarrow}\ \isavar{m}\ \isabound{w}\ \isabound{B}\ {\isacharequal}{\kern0pt}\ {\isacharparenleft}{\kern0pt}{\isasymexists}\isabound{x}{\isachardot}{\kern0pt}\ \isavar{P}\ \isabound{x}\ {\isasymand}\ \isavar{m}\ \isabound{x}\ \isabound{A}\ {\isasymand}\ \isaconst{gtg{\isacharunderscore}{\kern0pt}zv}\ \isavar{P}\ \isavar{m}\ {\isacharparenleft}{\kern0pt}\isaconst{case{\isacharunderscore}{\kern0pt}nat}\ \isabound{x}\ {\isacharparenleft}{\kern0pt}\isaconst{case{\isacharunderscore}{\kern0pt}nat}\ \isabound{w}\ \isavar{{\isasymeta}}{\isacharparenright}{\kern0pt}{\isacharparenright}{\kern0pt}\ \isavar{{\isasymphi}}{\isacharparenright}{\kern0pt}{\isacharparenright}{\kern0pt}{\isacharparenright}{\kern0pt}{\isacharparenright}{\kern0pt}}%
}%
\SNIP{Hybrids-Paper-Statements:thm:gtg-zv-rz+1-0}{%
\isakeywordONE{thm}\isamarkupfalse%
\ gtg{\isacharunderscore}{\kern0pt}zv{\isacharunderscore}{\kern0pt}rz%
\isanewline%
}%
\SNIP{Hybrids-Paper-Statements:thm:gtg-zv-rz+1-1}{%
\isa{\isaconst{zf{\isacharunderscore}{\kern0pt}syntax{\isachardot}{\kern0pt}zz{\isacharunderscore}{\kern0pt}zwf}\ {\isasymlbrace}\isaconst{roNot}{\isasymrbrace}\ {\isasymlbrace}\isaconst{roOr}{\isasymrbrace}\ {\isasymlbrace}\isaconst{roEq}{\isasymrbrace}\ {\isadigit{1}}{\isadigit{0}}\ {\isadigit{1}}{\isadigit{1}}\ \isavar{{\isasymphi}}\ {\isasymLongrightarrow}\ \isaconst{gtg{\isacharunderscore}{\kern0pt}zv}\ \isavar{P}\ \isavar{m}\ \isavar{{\isasymeta}}\ {\isacharparenleft}{\kern0pt}\isaconst{gtg{\isacharunderscore}{\kern0pt}rz}\ \isavar{k}\ \isavar{{\isasymphi}}{\isacharparenright}{\kern0pt}\ {\isacharequal}{\kern0pt}\ \isaconst{gtg{\isacharunderscore}{\kern0pt}zv}\ {\isacharparenleft}{\kern0pt}{\isasymlambda}\isabound{z}{\isachardot}{\kern0pt}\ \isavar{P}\ \isabound{z}\ {\isasymand}\ \isavar{m}\ \isabound{z}\ {\isacharparenleft}{\kern0pt}\isavar{{\isasymeta}}\ \isavar{k}{\isacharparenright}{\kern0pt}{\isacharparenright}{\kern0pt}\ \isavar{m}\ \isavar{{\isasymeta}}\ \isavar{{\isasymphi}}}%
}%
\SNIP{Hybrids-Paper-Statements:thm:gtg-zv-zcl-I+1-0}{%
\isakeywordONE{thm}\isamarkupfalse%
\ gtg{\isacharunderscore}{\kern0pt}zv{\isacharunderscore}{\kern0pt}zcl{\isacharunderscore}{\kern0pt}I%
\isanewline%
}%
\SNIP{Hybrids-Paper-Statements:thm:gtg-zv-zcl-I+1-1}{%
\isa{{\isacharparenleft}{\kern0pt}{\isasymAnd}\isabound{{\isasymeta}{\isacharprime}{\kern0pt}}{\isachardot}{\kern0pt}\ {\isacharparenleft}{\kern0pt}{\isasymAnd}\isabound{i}{\isachardot}{\kern0pt}\ \isabound{i}\ {\isacharless}{\kern0pt}\ \isavar{n}\ {\isasymLongrightarrow}\ \isavar{P}\ {\isacharparenleft}{\kern0pt}\isabound{{\isasymeta}{\isacharprime}{\kern0pt}}\ \isabound{i}{\isacharparenright}{\kern0pt}{\isacharparenright}{\kern0pt}\ {\isasymLongrightarrow}\ \isaconst{gtg{\isacharunderscore}{\kern0pt}zv}\ \isavar{P}\ \isavar{m}\ \isabound{{\isasymeta}{\isacharprime}{\kern0pt}}\ \isavar{{\isasymphi}}{\isacharparenright}{\kern0pt}\ {\isasymLongrightarrow}\ \isaconst{gtg{\isacharunderscore}{\kern0pt}zv}\ \isavar{P}\ \isavar{m}\ \isavar{{\isasymeta}}\ {\isacharparenleft}{\kern0pt}\isaconst{gtg{\isacharunderscore}{\kern0pt}zcl}\ \isavar{n}\ \isavar{{\isasymphi}}{\isacharparenright}{\kern0pt}}%
}%
\SNIP{Hybrids-Paper-Statements:thm:gtgc-closed-cAxA+1-0}{%
\isakeywordONE{thm}\isamarkupfalse%
\ gtgc{\isacharunderscore}{\kern0pt}closed{\isacharunderscore}{\kern0pt}cAxA%
\isanewline%
}%
\SNIP{Hybrids-Paper-Statements:thm:gtgc-closed-cAxA+1-1}{%
\isa{\isaconst{Syntax{\isacharunderscore}{\kern0pt}Term{\isachardot}{\kern0pt}closed}\ \isaconst{gtg{\isacharunderscore}{\kern0pt}cAxA}}%
}%
\SNIP{Hybrids-Paper-Statements:thm:gx-prf-memD+1-0}{%
\isakeywordONE{thm}\isamarkupfalse%
\ gx{\isacharunderscore}{\kern0pt}prf{\isacharunderscore}{\kern0pt}memD%
\isanewline%
}%
\SNIP{Hybrids-Paper-Statements:thm:gx-prf-memD+1-1}{%
\isa{{\isasymlbrakk}\isaconst{zf{\isacharunderscore}{\kern0pt}syntax{\isachardot}{\kern0pt}zz{\isacharunderscore}{\kern0pt}xwf{\isacharunderscore}{\kern0pt}prf}\ {\isasymlbrace}\isaconst{roNot}{\isasymrbrace}\ {\isasymlbrace}\isaconst{roOr}{\isasymrbrace}\ {\isasymlbrace}\isaconst{roEq}{\isasymrbrace}\ {\isadigit{1}}{\isadigit{0}}\ {\isadigit{1}}{\isadigit{1}}\ \isavar{X}\ \isavar{ar}\ \isavar{P}{\isacharsemicolon}{\kern0pt}\ \isavar{P}\ {\isasymC}{\isasymlbrakk}\isavar{H}\ {\isasymturnstile}\ \isavar{d}{\isasymrbrakk}{\isasymrbrakk}\ {\isasymLongrightarrow}\ {\isacharparenleft}{\kern0pt}{\isasymforall}\isabound{{\isasympsi}}{\isachardot}{\kern0pt}\ \isabound{{\isasympsi}}\ {\isacharbar}{\kern0pt}{\isasymin}{\isacharbar}{\kern0pt}\ \isavar{H}\ {\isasymlongrightarrow}\ \isaconst{zf{\isacharunderscore}{\kern0pt}syntax{\isachardot}{\kern0pt}zz{\isacharunderscore}{\kern0pt}xwf}\ {\isasymlbrace}\isaconst{roNot}{\isasymrbrace}\ {\isasymlbrace}\isaconst{roOr}{\isasymrbrace}\ {\isasymlbrace}\isaconst{roEq}{\isasymrbrace}\ {\isadigit{1}}{\isadigit{0}}\ {\isadigit{1}}{\isadigit{1}}\ \isavar{X}\ \isavar{ar}\ \isabound{{\isasympsi}}{\isacharparenright}{\kern0pt}\ {\isasymand}\ \isaconst{zf{\isacharunderscore}{\kern0pt}syntax{\isachardot}{\kern0pt}zz{\isacharunderscore}{\kern0pt}xwf}\ {\isasymlbrace}\isaconst{roNot}{\isasymrbrace}\ {\isasymlbrace}\isaconst{roOr}{\isasymrbrace}\ {\isasymlbrace}\isaconst{roEq}{\isasymrbrace}\ {\isadigit{1}}{\isadigit{0}}\ {\isadigit{1}}{\isadigit{1}}\ \isavar{X}\ \isavar{ar}\ \isavar{d}}%
}%
\SNIP{Hybrids-Paper-Statements:thm:gxd-ax+1-0}{%
\isakeywordONE{thm}\isamarkupfalse%
\ gxd{\isacharunderscore}{\kern0pt}ax%
\isanewline%
}%
\SNIP{Hybrids-Paper-Statements:thm:gxd-ax+1-1}{%
\isa{\isavar{AxP}\ \isavar{c}\ {\isasymLongrightarrow}\ \isaconst{gx{\isacharunderscore}{\kern0pt}zder}\ \isavar{Dn}\ \isavar{AxP}\ \isavar{P}\ \isavar{{\isasymGamma}}\ \isavar{c}}%
}%
\SNIP{Hybrids-Paper-Statements:thm:gxd-subs+1-0}{%
\isakeywordONE{thm}\isamarkupfalse%
\ gxd{\isacharunderscore}{\kern0pt}subs%
\isanewline%
}%
\SNIP{Hybrids-Paper-Statements:thm:gxd-subs+1-1}{%
\isa{\isavar{P}\ {\isasymC}{\isasymlbrakk}\isavar{{\isasymGamma}}\ {\isasymturnstile}\ \isavar{c}{\isasymrbrakk}\ {\isasymLongrightarrow}\ \isaconst{gx{\isacharunderscore}{\kern0pt}zder}\ \isavar{Dn}\ \isavar{AxP}\ \isavar{P}\ {\isacharparenleft}{\kern0pt}\isavar{M}\ {\isasymdownharpoonright}\ \isavar{{\isasymGamma}}{\isacharparenright}{\kern0pt}\ {\isacharparenleft}{\kern0pt}\isavar{M}\ {\isasymdownharpoonright}\ \isavar{c}{\isacharparenright}{\kern0pt}}%
}%
\SNIP{Hybrids-Paper-Statements:thm:gxwf-Eq-var+1-0}{%
\isakeywordONE{thm}\isamarkupfalse%
\ gxwf{\isacharunderscore}{\kern0pt}Eq{\isacharunderscore}{\kern0pt}var%
\isanewline%
}%
\SNIP{Hybrids-Paper-Statements:thm:gxwf-Eq-var+1-1}{%
\isa{\isaconst{zf{\isacharunderscore}{\kern0pt}syntax{\isachardot}{\kern0pt}zz{\isacharunderscore}{\kern0pt}xwf}\ {\isasymlbrace}\isaconst{roNot}{\isasymrbrace}\ {\isasymlbrace}\isaconst{roOr}{\isasymrbrace}\ {\isasymlbrace}\isaconst{roEq}{\isasymrbrace}\ {\isadigit{1}}{\isadigit{0}}\ {\isadigit{1}}{\isadigit{1}}\ \isavar{X}\ \isavar{ar}\ {\isacharparenleft}{\kern0pt}\isavar{a}\ \isactrlbold {\isacharequal}{\kern0pt}\ \isavar{b}{\isacharparenright}{\kern0pt}\ {\isasymLongrightarrow}\ {\isasymexists}\isabound{p}\ \isabound{q}{\isachardot}{\kern0pt}\ \isavar{a}\ {\isacharequal}{\kern0pt}\ \isaconst{trmVar}\ \isabound{p}\ {\isasymand}\ \isavar{b}\ {\isacharequal}{\kern0pt}\ \isaconst{trmVar}\ \isabound{q}}%
}%
\SNIP{Hybrids-Paper-Statements:thm:gxwf-binst-var+1-0}{%
\isakeywordONE{thm}\isamarkupfalse%
\ gxwf{\isacharunderscore}{\kern0pt}binst{\isacharunderscore}{\kern0pt}var%
\isanewline%
}%
\SNIP{Hybrids-Paper-Statements:thm:gxwf-binst-var+1-1}{%
\isa{{\isasymlbrakk}\isaconst{zf{\isacharunderscore}{\kern0pt}syntax{\isachardot}{\kern0pt}zz{\isacharunderscore}{\kern0pt}xwf}\ {\isasymlbrace}\isaconst{roNot}{\isasymrbrace}\ {\isasymlbrace}\isaconst{roOr}{\isasymrbrace}\ {\isasymlbrace}\isaconst{roEq}{\isasymrbrace}\ {\isadigit{1}}{\isadigit{0}}\ {\isadigit{1}}{\isadigit{1}}\ \isavar{X}\ \isavar{ar}\ \isavar{b}{\isacharsemicolon}{\kern0pt}\ \isaconst{zf{\isacharunderscore}{\kern0pt}syntax{\isachardot}{\kern0pt}zz{\isacharunderscore}{\kern0pt}xwf}\ {\isasymlbrace}\isaconst{roNot}{\isasymrbrace}\ {\isasymlbrace}\isaconst{roOr}{\isasymrbrace}\ {\isasymlbrace}\isaconst{roEq}{\isasymrbrace}\ {\isadigit{1}}{\isadigit{0}}\ {\isadigit{1}}{\isadigit{1}}\ \isavar{X}\ \isavar{ar}\ {\isacharparenleft}{\kern0pt}\isaconst{binst}\ \isavar{a}\ \isavar{b}{\isacharparenright}{\kern0pt}{\isasymrbrakk}\ {\isasymLongrightarrow}\ {\isasymexists}\isabound{q}{\isachardot}{\kern0pt}\ \isaconst{binst}\ \isavar{a}\ \isavar{b}\ {\isacharequal}{\kern0pt}\ \isaconst{binst}\ {\isacharparenleft}{\kern0pt}\isaconst{trmVar}\ \isabound{q}{\isacharparenright}{\kern0pt}\ \isavar{b}}%
}%
\SNIP{Hybrids-Paper-Statements:thm:gxwf-empty+1-0}{%
\isakeywordONE{thm}\isamarkupfalse%
\ gxwf{\isacharunderscore}{\kern0pt}empty%
\isanewline%
}%
\SNIP{Hybrids-Paper-Statements:thm:gxwf-empty+1-1}{%
\isa{\isaconst{zf{\isacharunderscore}{\kern0pt}syntax{\isachardot}{\kern0pt}zz{\isacharunderscore}{\kern0pt}xwf}\ {\isasymlbrace}\isaconst{roNot}{\isasymrbrace}\ {\isasymlbrace}\isaconst{roOr}{\isasymrbrace}\ {\isasymlbrace}\isaconst{roEq}{\isasymrbrace}\ {\isadigit{1}}{\isadigit{0}}\ {\isadigit{1}}{\isadigit{1}}\ {\isacharbraceleft}{\kern0pt}{\isacharbraceright}{\kern0pt}\ \isavar{ar}\ {\isacharequal}{\kern0pt}\ \isaconst{zf{\isacharunderscore}{\kern0pt}syntax{\isachardot}{\kern0pt}zz{\isacharunderscore}{\kern0pt}zwf}\ {\isasymlbrace}\isaconst{roNot}{\isasymrbrace}\ {\isasymlbrace}\isaconst{roOr}{\isasymrbrace}\ {\isasymlbrace}\isaconst{roEq}{\isasymrbrace}\ {\isadigit{1}}{\isadigit{0}}\ {\isadigit{1}}{\isadigit{1}}}%
}%
\SNIP{Hybrids-Paper-Statements:thm:gxwf-ren-D+1-0}{%
\isakeywordONE{thm}\isamarkupfalse%
\ gxwf{\isacharunderscore}{\kern0pt}ren{\isacharunderscore}{\kern0pt}D%
\isanewline%
}%
\SNIP{Hybrids-Paper-Statements:thm:gxwf-ren-D+1-1}{%
\isa{{\isasymlbrakk}{\isasymAnd}\isabound{i}{\isachardot}{\kern0pt}\ {\isasymexists}\isabound{q}{\isachardot}{\kern0pt}\ \isavar{{\isasymsigma}}\ \isabound{i}\ {\isacharequal}{\kern0pt}\ \isaconst{trmVar}\ \isabound{q}{\isacharsemicolon}{\kern0pt}\ \isaconst{zf{\isacharunderscore}{\kern0pt}syntax{\isachardot}{\kern0pt}zz{\isacharunderscore}{\kern0pt}xwf}\ {\isasymlbrace}\isaconst{roNot}{\isasymrbrace}\ {\isasymlbrace}\isaconst{roOr}{\isasymrbrace}\ {\isasymlbrace}\isaconst{roEq}{\isasymrbrace}\ {\isadigit{1}}{\isadigit{0}}\ {\isadigit{1}}{\isadigit{1}}\ \isavar{X}\ \isavar{ar}\ {\isacharparenleft}{\kern0pt}\isavar{{\isasymsigma}}\ {\isasymdownharpoonleft}\ \isavar{t}{\isacharparenright}{\kern0pt}{\isasymrbrakk}\ {\isasymLongrightarrow}\ \isaconst{zf{\isacharunderscore}{\kern0pt}syntax{\isachardot}{\kern0pt}zz{\isacharunderscore}{\kern0pt}xwf}\ {\isasymlbrace}\isaconst{roNot}{\isasymrbrace}\ {\isasymlbrace}\isaconst{roOr}{\isasymrbrace}\ {\isasymlbrace}\isaconst{roEq}{\isasymrbrace}\ {\isadigit{1}}{\isadigit{0}}\ {\isadigit{1}}{\isadigit{1}}\ \isavar{X}\ \isavar{ar}\ \isavar{t}}%
}%
\SNIP{Hybrids-Paper-Statements:thm:gxwf-rep-D+1-0}{%
\isakeywordONE{thm}\isamarkupfalse%
\ gxwf{\isacharunderscore}{\kern0pt}rep{\isacharunderscore}{\kern0pt}D%
\isanewline%
}%
\SNIP{Hybrids-Paper-Statements:thm:gxwf-rep-D+1-1}{%
\isa{\isaconst{zf{\isacharunderscore}{\kern0pt}syntax{\isachardot}{\kern0pt}zz{\isacharunderscore}{\kern0pt}xwf}\ {\isasymlbrace}\isaconst{roNot}{\isasymrbrace}\ {\isasymlbrace}\isaconst{roOr}{\isasymrbrace}\ {\isasymlbrace}\isaconst{roEq}{\isasymrbrace}\ {\isadigit{1}}{\isadigit{0}}\ {\isadigit{1}}{\isadigit{1}}\ \isavar{X}\ \isavar{ar}\ {\isacharparenleft}{\kern0pt}\isaconst{zf{\isacharunderscore}{\kern0pt}syntax{\isachardot}{\kern0pt}zf{\isacharunderscore}{\kern0pt}rep}\ {\isasymlbrace}\isaconst{roNot}{\isasymrbrace}\ {\isasymlbrace}\isaconst{roOr}{\isasymrbrace}\ {\isasymlbrace}\isaconst{roEq}{\isasymrbrace}\ {\isadigit{1}}{\isadigit{0}}\ {\isadigit{1}}{\isadigit{1}}\ \isavar{{\isasymphi}}{\isacharparenright}{\kern0pt}\ {\isasymLongrightarrow}\ \isaconst{zf{\isacharunderscore}{\kern0pt}syntax{\isachardot}{\kern0pt}zz{\isacharunderscore}{\kern0pt}xwf}\ {\isasymlbrace}\isaconst{roNot}{\isasymrbrace}\ {\isasymlbrace}\isaconst{roOr}{\isasymrbrace}\ {\isasymlbrace}\isaconst{roEq}{\isasymrbrace}\ {\isadigit{1}}{\isadigit{0}}\ {\isadigit{1}}{\isadigit{1}}\ \isavar{X}\ \isavar{ar}\ \isavar{{\isasymphi}}}%
}%
\SNIP{Hybrids-Paper-Statements:thm:gxwf-subf-var+1-0}{%
\isakeywordONE{thm}\isamarkupfalse%
\ gxwf{\isacharunderscore}{\kern0pt}subf{\isacharunderscore}{\kern0pt}var%
\isanewline%
}%
\SNIP{Hybrids-Paper-Statements:thm:gxwf-subf-var+1-1}{%
\isa{{\isasymlbrakk}\isaconst{zf{\isacharunderscore}{\kern0pt}syntax{\isachardot}{\kern0pt}zz{\isacharunderscore}{\kern0pt}xwf}\ {\isasymlbrace}\isaconst{roNot}{\isasymrbrace}\ {\isasymlbrace}\isaconst{roOr}{\isasymrbrace}\ {\isasymlbrace}\isaconst{roEq}{\isasymrbrace}\ {\isadigit{1}}{\isadigit{0}}\ {\isadigit{1}}{\isadigit{1}}\ \isavar{X}\ \isavar{ar}\ \isavar{b}{\isacharsemicolon}{\kern0pt}\ \isaconst{zf{\isacharunderscore}{\kern0pt}syntax{\isachardot}{\kern0pt}zz{\isacharunderscore}{\kern0pt}xwf}\ {\isasymlbrace}\isaconst{roNot}{\isasymrbrace}\ {\isasymlbrace}\isaconst{roOr}{\isasymrbrace}\ {\isasymlbrace}\isaconst{roEq}{\isasymrbrace}\ {\isadigit{1}}{\isadigit{0}}\ {\isadigit{1}}{\isadigit{1}}\ \isavar{X}\ \isavar{ar}\ {\isacharparenleft}{\kern0pt}\isavar{{\isasymsigma}}\ {\isasymdownharpoonleft}\ \isavar{b}{\isacharparenright}{\kern0pt}{\isacharsemicolon}{\kern0pt}\ \isaconst{free}\ \isavar{i}\ \isavar{b}{\isasymrbrakk}\ {\isasymLongrightarrow}\ {\isasymexists}\isabound{q}{\isachardot}{\kern0pt}\ \isavar{{\isasymsigma}}\ \isavar{i}\ {\isacharequal}{\kern0pt}\ \isaconst{trmVar}\ \isabound{q}}%
}%
\SNIP{Hybrids-Paper-Statements:thm:gz-derives-zder+1-0}{%
\isakeywordONE{thm}\isamarkupfalse%
\ gz{\isacharunderscore}{\kern0pt}derives{\isacharunderscore}{\kern0pt}zder%
\isanewline%
}%
\SNIP{Hybrids-Paper-Statements:thm:gz-derives-zder+1-1}{%
\isa{\isaconst{zf{\isacharunderscore}{\kern0pt}syntax{\isachardot}{\kern0pt}derives}\ {\isasymlbrace}\isaconst{roNot}{\isasymrbrace}\ {\isasymlbrace}\isaconst{roOr}{\isasymrbrace}\ {\isasymlbrace}\isaconst{roEq}{\isasymrbrace}\ {\isadigit{1}}{\isadigit{0}}\ {\isadigit{1}}{\isadigit{1}}\ \isavar{wac}\ \isavar{P}\ \isavar{{\isasymGamma}}\ \isavar{c}\ {\isasymLongrightarrow}\ \isaconst{gz{\isacharunderscore}{\kern0pt}zder}\ {\isacharparenleft}{\kern0pt}{\isasymlambda}{\isacharunderscore}{\kern0pt}{\isachardot}{\kern0pt}\ \isaconst{True}{\isacharparenright}{\kern0pt}\ {\isacharparenleft}{\kern0pt}{\isasymlambda}{\isacharunderscore}{\kern0pt}{\isachardot}{\kern0pt}\ \isaconst{True}{\isacharparenright}{\kern0pt}\ \isavar{wac}\ \isavar{P}\ \isavar{{\isasymGamma}}\ \isavar{c}}%
}%
\SNIP{Hybrids-Paper-Statements:thm:gz-valid-derives-zder+1-0}{%
\isakeywordONE{thm}\isamarkupfalse%
\ gz{\isacharunderscore}{\kern0pt}valid{\isacharunderscore}{\kern0pt}derives{\isacharunderscore}{\kern0pt}zder%
\isanewline%
}%
\SNIP{Hybrids-Paper-Statements:thm:gz-valid-derives-zder+1-1}{%
\isa{\isaconst{prf{\isacharunderscore}{\kern0pt}derives{\isachardot}{\kern0pt}valid}\ {\isacharparenleft}{\kern0pt}\isaconst{zf{\isacharunderscore}{\kern0pt}syntax{\isachardot}{\kern0pt}derives}\ {\isasymlbrace}\isaconst{roNot}{\isasymrbrace}\ {\isasymlbrace}\isaconst{roOr}{\isasymrbrace}\ {\isasymlbrace}\isaconst{roEq}{\isasymrbrace}\ {\isadigit{1}}{\isadigit{0}}\ {\isadigit{1}}{\isadigit{1}}\ \isavar{wac}{\isacharparenright}{\kern0pt}\ \isavar{P}\ {\isasymLongrightarrow}\ \isaconst{prf{\isacharunderscore}{\kern0pt}derives{\isachardot}{\kern0pt}valid}\ {\isacharparenleft}{\kern0pt}\isaconst{gz{\isacharunderscore}{\kern0pt}zder}\ {\isacharparenleft}{\kern0pt}{\isasymlambda}{\isacharunderscore}{\kern0pt}{\isachardot}{\kern0pt}\ \isaconst{True}{\isacharparenright}{\kern0pt}\ {\isacharparenleft}{\kern0pt}{\isasymlambda}{\isacharunderscore}{\kern0pt}{\isachardot}{\kern0pt}\ \isaconst{True}{\isacharparenright}{\kern0pt}\ \isavar{wac}{\isacharparenright}{\kern0pt}\ \isavar{P}}%
}%
\SNIP{Hybrids-Paper-Statements:thm:gz-zder-derives+1-0}{%
\isakeywordONE{thm}\isamarkupfalse%
\ gz{\isacharunderscore}{\kern0pt}zder{\isacharunderscore}{\kern0pt}derives%
\isanewline%
}%
\SNIP{Hybrids-Paper-Statements:thm:gz-zder-derives+1-1}{%
\isa{\isaconst{gz{\isacharunderscore}{\kern0pt}zder}\ \isavar{Dn}\ \isavar{Ax}\ \isavar{wac}\ \isavar{P}\ \isavar{{\isasymGamma}}\ \isavar{c}\ {\isasymLongrightarrow}\ \isaconst{zf{\isacharunderscore}{\kern0pt}syntax{\isachardot}{\kern0pt}derives}\ {\isasymlbrace}\isaconst{roNot}{\isasymrbrace}\ {\isasymlbrace}\isaconst{roOr}{\isasymrbrace}\ {\isasymlbrace}\isaconst{roEq}{\isasymrbrace}\ {\isadigit{1}}{\isadigit{0}}\ {\isadigit{1}}{\isadigit{1}}\ \isavar{wac}\ \isavar{P}\ \isavar{{\isasymGamma}}\ \isavar{c}}%
}%
\SNIP{Hybrids-Paper-Statements:thm:gz-zder-gx+1-0}{%
\isakeywordONE{thm}\isamarkupfalse%
\ gz{\isacharunderscore}{\kern0pt}zder{\isacharunderscore}{\kern0pt}gx%
\isanewline%
}%
\SNIP{Hybrids-Paper-Statements:thm:gz-zder-gx+1-1}{%
\isa{\isaconst{gz{\isacharunderscore}{\kern0pt}zder}\ \isavar{Dn}\ \isavar{Ax}\ \isavar{wac}\ {\isacharequal}{\kern0pt}\ \isaconst{gx{\isacharunderscore}{\kern0pt}zder}\ \isavar{Dn}\ {\isacharparenleft}{\kern0pt}{\isasymlambda}\isabound{c}{\isachardot}{\kern0pt}\ \isaconst{zf{\isacharunderscore}{\kern0pt}syntax{\isachardot}{\kern0pt}zf{\isacharunderscore}{\kern0pt}axiom}\ {\isasymlbrace}\isaconst{roNot}{\isasymrbrace}\ {\isasymlbrace}\isaconst{roOr}{\isasymrbrace}\ {\isasymlbrace}\isaconst{roEq}{\isasymrbrace}\ {\isadigit{1}}{\isadigit{0}}\ {\isadigit{1}}{\isadigit{1}}\ \isavar{wac}\ \isabound{c}\ {\isasymand}\ \isavar{Ax}\ \isabound{c}{\isacharparenright}{\kern0pt}}%
}%
\SNIP{Hybrids-Paper-Statements:thm:gzcm-hf-fin-consistent+1-0}{%
\isakeywordONE{thm}\isamarkupfalse%
\ gzcm{\isacharunderscore}{\kern0pt}hf{\isacharunderscore}{\kern0pt}fin{\isacharunderscore}{\kern0pt}consistent%
\isanewline%
}%
\SNIP{Hybrids-Paper-Statements:thm:gzcm-hf-fin-consistent+1-1}{%
\isa{\isaconst{PInf}\ {\isasymnotin}\ \isavar{gp}\ {\isasymLongrightarrow}\ {\isasymnot}\ \isaconst{gzf{\isacharunderscore}{\kern0pt}ent}\ \isavar{gp}\ {\isacharbraceleft}{\kern0pt}{\isacharbar}{\kern0pt}{\isacharbar}{\kern0pt}{\isacharbraceright}{\kern0pt}\ {\isacharparenleft}{\kern0pt}\isactrlbold {\isadigit{0}}\ \isactrlbold {\isacharequal}{\kern0pt}\ \isactrlbold {\isadigit{1}}{\isacharparenright}{\kern0pt}}%
}%
\SNIP{Hybrids-Paper-Statements:thm:gzder-gx+1-0}{%
\isakeywordONE{thm}\isamarkupfalse%
\ gzder{\isacharunderscore}{\kern0pt}gx%
\isanewline%
}%
\SNIP{Hybrids-Paper-Statements:thm:gzder-gx+1-1}{%
\isa{\isaconst{zf{\isacharunderscore}{\kern0pt}syntax{\isachardot}{\kern0pt}derives}\ {\isasymlbrace}\isaconst{roNot}{\isasymrbrace}\ {\isasymlbrace}\isaconst{roOr}{\isasymrbrace}\ {\isasymlbrace}\isaconst{roEq}{\isasymrbrace}\ {\isadigit{1}}{\isadigit{0}}\ {\isadigit{1}}{\isadigit{1}}\ \isavar{wac}\ \isavar{P}\ \isavar{{\isasymGamma}}\ \isavar{c}\ {\isacharequal}{\kern0pt}\ \isaconst{gx{\isacharunderscore}{\kern0pt}zder}\ {\isacharparenleft}{\kern0pt}{\isasymlambda}{\isacharunderscore}{\kern0pt}{\isachardot}{\kern0pt}\ \isaconst{True}{\isacharparenright}{\kern0pt}\ {\isacharparenleft}{\kern0pt}\isaconst{zf{\isacharunderscore}{\kern0pt}syntax{\isachardot}{\kern0pt}zf{\isacharunderscore}{\kern0pt}axiom}\ {\isasymlbrace}\isaconst{roNot}{\isasymrbrace}\ {\isasymlbrace}\isaconst{roOr}{\isasymrbrace}\ {\isasymlbrace}\isaconst{roEq}{\isasymrbrace}\ {\isadigit{1}}{\isadigit{0}}\ {\isadigit{1}}{\isadigit{1}}\ \isavar{wac}{\isacharparenright}{\kern0pt}\ \isavar{P}\ \isavar{{\isasymGamma}}\ \isavar{c}}%
}%
\SNIP{Hybrids-Paper-Statements:thm:gzf-base-fin-consistent+1-0}{%
\isakeywordONE{thm}\isamarkupfalse%
\ gzf{\isacharunderscore}{\kern0pt}base{\isacharunderscore}{\kern0pt}fin{\isacharunderscore}{\kern0pt}consistent%
\isanewline%
}%
\SNIP{Hybrids-Paper-Statements:thm:gzf-base-fin-consistent+1-1}{%
\isa{{\isasymnot}\ \isaconst{gzf{\isacharunderscore}{\kern0pt}base{\isacharunderscore}{\kern0pt}fin{\isacharunderscore}{\kern0pt}ent}\ {\isacharbraceleft}{\kern0pt}{\isacharbar}{\kern0pt}{\isacharbar}{\kern0pt}{\isacharbraceright}{\kern0pt}\ {\isacharparenleft}{\kern0pt}\isactrlbold {\isadigit{0}}\ \isactrlbold {\isacharequal}{\kern0pt}\ \isactrlbold {\isadigit{1}}{\isacharparenright}{\kern0pt}}%
}%
\SNIP{Hybrids-Paper-Statements:thm:gzf-base-zf-embed+1-0}{%
\isakeywordONE{thm}\isamarkupfalse%
\ gzf{\isacharunderscore}{\kern0pt}base{\isacharunderscore}{\kern0pt}zf{\isacharunderscore}{\kern0pt}embed%
\isanewline%
}%
\SNIP{Hybrids-Paper-Statements:thm:gzf-base-zf-embed+1-1}{%
\isa{{\isasymlbrakk}\isaconst{prf{\isacharunderscore}{\kern0pt}derives{\isachardot}{\kern0pt}valid}\ {\isacharparenleft}{\kern0pt}\isaconst{zf{\isacharunderscore}{\kern0pt}syntax{\isachardot}{\kern0pt}derives}\ {\isasymlbrace}\isaconst{roNot}{\isasymrbrace}\ {\isasymlbrace}\isaconst{roOr}{\isasymrbrace}\ {\isasymlbrace}\isaconst{roEq}{\isasymrbrace}\ {\isadigit{1}}{\isadigit{0}}\ {\isadigit{1}}{\isadigit{1}}\ \isavar{wac}{\isacharparenright}{\kern0pt}\ \isavar{P}{\isacharsemicolon}{\kern0pt}\ \isaconst{zf{\isacharunderscore}{\kern0pt}syntax{\isachardot}{\kern0pt}zz{\isacharunderscore}{\kern0pt}zwf{\isacharunderscore}{\kern0pt}prf}\ {\isasymlbrace}\isaconst{roNot}{\isasymrbrace}\ {\isasymlbrace}\isaconst{roOr}{\isasymrbrace}\ {\isasymlbrace}\isaconst{roEq}{\isasymrbrace}\ {\isadigit{1}}{\isadigit{0}}\ {\isadigit{1}}{\isadigit{1}}\ \isavar{P}{\isacharsemicolon}{\kern0pt}\ \isavar{P}\ {\isasymC}{\isasymlbrakk}\isavar{{\isasymGamma}}\ {\isasymturnstile}\ \isavar{c}{\isasymrbrakk}{\isacharsemicolon}{\kern0pt}\ {\isasymAnd}\isabound{i}{\isachardot}{\kern0pt}\ \isaconst{free}\ \isabound{i}\ \isavar{{\isasymGamma}}\ {\isasymLongrightarrow}\ \isabound{i}\ {\isacharbar}{\kern0pt}{\isasymin}{\isacharbar}{\kern0pt}\ \isavar{X}{\isacharsemicolon}{\kern0pt}\ {\isasymAnd}\isabound{i}{\isachardot}{\kern0pt}\ \isaconst{free}\ \isabound{i}\ \isavar{c}\ {\isasymLongrightarrow}\ \isabound{i}\ {\isacharbar}{\kern0pt}{\isasymin}{\isacharbar}{\kern0pt}\ \isavar{X}{\isasymrbrakk}\ {\isasymLongrightarrow}\ \isaconst{gzf{\isacharunderscore}{\kern0pt}base{\isacharunderscore}{\kern0pt}ent}\ {\isacharparenleft}{\kern0pt}\isaconst{gset{\isacharunderscore}{\kern0pt}sigW{\isachardot}{\kern0pt}gzTh}\ \isaconst{gzS}\ \isavar{X}\ {\isacharbar}{\kern0pt}{\isasymunion}{\isacharbar}{\kern0pt}\ \isaconst{gset{\isacharunderscore}{\kern0pt}ops{\isachardot}{\kern0pt}gz{\isacharunderscore}{\kern0pt}tr}\ \isaconst{gzEq}\ \isaconst{gzMem}\ \isaconst{gzAll}\ {\isacharbar}{\kern0pt}{\isacharbackquote}{\kern0pt}{\isacharbar}{\kern0pt}\ \isavar{{\isasymGamma}}{\isacharparenright}{\kern0pt}\ {\isacharparenleft}{\kern0pt}\isaconst{gset{\isacharunderscore}{\kern0pt}ops{\isachardot}{\kern0pt}gz{\isacharunderscore}{\kern0pt}tr}\ \isaconst{gzEq}\ \isaconst{gzMem}\ \isaconst{gzAll}\ \isavar{c}{\isacharparenright}{\kern0pt}}%
}%
\SNIP{Hybrids-Paper-Statements:thm:gzf-bati+1-0}{%
\isakeywordONE{thm}\isamarkupfalse%
\ gzf{\isacharunderscore}{\kern0pt}bati%
\isanewline%
}%
\SNIP{Hybrids-Paper-Statements:thm:gzf-bati+1-1}{%
\isa{\isaconst{gsetW{\isacharunderscore}{\kern0pt}bati}\ \isaconst{gzS}\ \isaconst{gzEq}\ \isaconst{gzMem}\ \isaconst{gzAll}\ {\isacharparenleft}{\kern0pt}\isaconst{wftx}\ \isaconst{gzE}{\isacharparenright}{\kern0pt}\ {\isacharparenleft}{\kern0pt}\isaconst{hstepx}\ \isaconst{gzE}{\isacharparenright}{\kern0pt}\ {\isacharparenleft}{\kern0pt}\isaconst{gzf{\isacharunderscore}{\kern0pt}ent}\ \isavar{gp}{\isacharparenright}{\kern0pt}}%
}%
\SNIP{Hybrids-Paper-Statements:thm:gzf-conv+1-0}{%
\isakeywordONE{thm}\isamarkupfalse%
\ gzf{\isacharunderscore}{\kern0pt}conv%
\isanewline%
}%
\SNIP{Hybrids-Paper-Statements:thm:gzf-conv+1-1}{%
\isa{\isaconst{gsetW{\isacharunderscore}{\kern0pt}conv}\ \isaconst{gzS}\ \isaconst{gzEq}\ \isaconst{gzMem}\ \isaconst{gzAll}\ {\isacharparenleft}{\kern0pt}\isaconst{wftx}\ \isaconst{gzE}{\isacharparenright}{\kern0pt}\ {\isacharparenleft}{\kern0pt}\isaconst{hstepx}\ \isaconst{gzE}{\isacharparenright}{\kern0pt}\ {\isacharparenleft}{\kern0pt}\isaconst{gzf{\isacharunderscore}{\kern0pt}ent}\ \isavar{gp}{\isacharparenright}{\kern0pt}}%
}%
\SNIP{Hybrids-Paper-Statements:thm:gzf-empty+1-0}{%
\isakeywordONE{thm}\isamarkupfalse%
\ gzf{\isacharunderscore}{\kern0pt}empty%
\isanewline%
}%
\SNIP{Hybrids-Paper-Statements:thm:gzf-empty+1-1}{%
\isa{\isaconst{gsetW{\isacharunderscore}{\kern0pt}empty}\ \isaconst{gzS}\ \isaconst{gzEq}\ \isaconst{gzMem}\ \isaconst{gzAll}\ {\isacharparenleft}{\kern0pt}\isaconst{wftx}\ \isaconst{gzE}{\isacharparenright}{\kern0pt}\ {\isacharparenleft}{\kern0pt}\isaconst{hstepx}\ \isaconst{gzE}{\isacharparenright}{\kern0pt}\ {\isacharparenleft}{\kern0pt}\isaconst{gzf{\isacharunderscore}{\kern0pt}ent}\ \isavar{gp}{\isacharparenright}{\kern0pt}\ \isaconst{gzEmp}}%
}%
\SNIP{Hybrids-Paper-Statements:thm:gzf-ext+1-0}{%
\isakeywordONE{thm}\isamarkupfalse%
\ gzf{\isacharunderscore}{\kern0pt}ext%
\isanewline%
}%
\SNIP{Hybrids-Paper-Statements:thm:gzf-ext+1-1}{%
\isa{\isaconst{gsetW{\isacharunderscore}{\kern0pt}ext}\ \isaconst{gzS}\ \isaconst{gzEq}\ \isaconst{gzMem}\ \isaconst{gzAll}\ {\isacharparenleft}{\kern0pt}\isaconst{wftx}\ \isaconst{gzE}{\isacharparenright}{\kern0pt}\ {\isacharparenleft}{\kern0pt}\isaconst{hstepx}\ \isaconst{gzE}{\isacharparenright}{\kern0pt}\ {\isacharparenleft}{\kern0pt}\isaconst{gzf{\isacharunderscore}{\kern0pt}ent}\ \isavar{gp}{\isacharparenright}{\kern0pt}}%
}%
\SNIP{Hybrids-Paper-Statements:thm:gzf-full-fin-consistent+1-0}{%
\isakeywordONE{thm}\isamarkupfalse%
\ gzf{\isacharunderscore}{\kern0pt}full{\isacharunderscore}{\kern0pt}fin{\isacharunderscore}{\kern0pt}consistent%
\isanewline%
}%
\SNIP{Hybrids-Paper-Statements:thm:gzf-full-fin-consistent+1-1}{%
\isa{{\isasymnot}\ \isaconst{gzf{\isacharunderscore}{\kern0pt}full{\isacharunderscore}{\kern0pt}fin{\isacharunderscore}{\kern0pt}ent}\ {\isacharbraceleft}{\kern0pt}{\isacharbar}{\kern0pt}{\isacharbar}{\kern0pt}{\isacharbraceright}{\kern0pt}\ {\isacharparenleft}{\kern0pt}\isactrlbold {\isadigit{0}}\ \isactrlbold {\isacharequal}{\kern0pt}\ \isactrlbold {\isadigit{1}}{\isacharparenright}{\kern0pt}}%
}%
\SNIP{Hybrids-Paper-Statements:thm:gzf-full-fin-recs-consistent+1-0}{%
\isakeywordONE{thm}\isamarkupfalse%
\ gzf{\isacharunderscore}{\kern0pt}full{\isacharunderscore}{\kern0pt}fin{\isacharunderscore}{\kern0pt}recs{\isacharunderscore}{\kern0pt}consistent%
\isanewline%
}%
\SNIP{Hybrids-Paper-Statements:thm:gzf-full-fin-recs-consistent+1-1}{%
\isa{{\isasymnot}\ \isaconst{gzf{\isacharunderscore}{\kern0pt}ent}\ {\isacharparenleft}{\kern0pt}\isaconst{gzf{\isacharunderscore}{\kern0pt}full{\isacharunderscore}{\kern0pt}fin}\ {\isasymunion}\ {\isacharbraceleft}{\kern0pt}\isaconst{PRecS}{\isacharbraceright}{\kern0pt}{\isacharparenright}{\kern0pt}\ {\isacharbraceleft}{\kern0pt}{\isacharbar}{\kern0pt}{\isacharbar}{\kern0pt}{\isacharbraceright}{\kern0pt}\ {\isacharparenleft}{\kern0pt}\isactrlbold {\isadigit{0}}\ \isactrlbold {\isacharequal}{\kern0pt}\ \isactrlbold {\isadigit{1}}{\isacharparenright}{\kern0pt}}%
}%
\SNIP{Hybrids-Paper-Statements:thm:gzf-full-zf-embed+1-0}{%
\isakeywordONE{thm}\isamarkupfalse%
\ gzf{\isacharunderscore}{\kern0pt}full{\isacharunderscore}{\kern0pt}zf{\isacharunderscore}{\kern0pt}embed%
\isanewline%
}%
\SNIP{Hybrids-Paper-Statements:thm:gzf-full-zf-embed+1-1}{%
\isa{{\isasymlbrakk}\isaconst{prf{\isacharunderscore}{\kern0pt}derives{\isachardot}{\kern0pt}valid}\ {\isacharparenleft}{\kern0pt}\isaconst{zf{\isacharunderscore}{\kern0pt}syntax{\isachardot}{\kern0pt}derives}\ {\isasymlbrace}\isaconst{roNot}{\isasymrbrace}\ {\isasymlbrace}\isaconst{roOr}{\isasymrbrace}\ {\isasymlbrace}\isaconst{roEq}{\isasymrbrace}\ {\isadigit{1}}{\isadigit{0}}\ {\isadigit{1}}{\isadigit{1}}\ \isavar{wac}{\isacharparenright}{\kern0pt}\ \isavar{P}{\isacharsemicolon}{\kern0pt}\ \isaconst{zf{\isacharunderscore}{\kern0pt}syntax{\isachardot}{\kern0pt}zz{\isacharunderscore}{\kern0pt}zwf{\isacharunderscore}{\kern0pt}prf}\ {\isasymlbrace}\isaconst{roNot}{\isasymrbrace}\ {\isasymlbrace}\isaconst{roOr}{\isasymrbrace}\ {\isasymlbrace}\isaconst{roEq}{\isasymrbrace}\ {\isadigit{1}}{\isadigit{0}}\ {\isadigit{1}}{\isadigit{1}}\ \isavar{P}{\isacharsemicolon}{\kern0pt}\ \isavar{P}\ {\isasymC}{\isasymlbrakk}\isavar{{\isasymGamma}}\ {\isasymturnstile}\ \isavar{c}{\isasymrbrakk}{\isacharsemicolon}{\kern0pt}\ {\isasymAnd}\isabound{i}{\isachardot}{\kern0pt}\ \isaconst{free}\ \isabound{i}\ \isavar{{\isasymGamma}}\ {\isasymLongrightarrow}\ \isabound{i}\ {\isacharbar}{\kern0pt}{\isasymin}{\isacharbar}{\kern0pt}\ \isavar{X}{\isacharsemicolon}{\kern0pt}\ {\isasymAnd}\isabound{i}{\isachardot}{\kern0pt}\ \isaconst{free}\ \isabound{i}\ \isavar{c}\ {\isasymLongrightarrow}\ \isabound{i}\ {\isacharbar}{\kern0pt}{\isasymin}{\isacharbar}{\kern0pt}\ \isavar{X}{\isasymrbrakk}\ {\isasymLongrightarrow}\ \isaconst{gzf{\isacharunderscore}{\kern0pt}full{\isacharunderscore}{\kern0pt}ent}\ {\isacharparenleft}{\kern0pt}\isaconst{gset{\isacharunderscore}{\kern0pt}sigW{\isachardot}{\kern0pt}gzTh}\ \isaconst{gzS}\ \isavar{X}\ {\isacharbar}{\kern0pt}{\isasymunion}{\isacharbar}{\kern0pt}\ \isaconst{gset{\isacharunderscore}{\kern0pt}ops{\isachardot}{\kern0pt}gz{\isacharunderscore}{\kern0pt}tr}\ \isaconst{gzEq}\ \isaconst{gzMem}\ \isaconst{gzAll}\ {\isacharbar}{\kern0pt}{\isacharbackquote}{\kern0pt}{\isacharbar}{\kern0pt}\ \isavar{{\isasymGamma}}{\isacharparenright}{\kern0pt}\ {\isacharparenleft}{\kern0pt}\isaconst{gset{\isacharunderscore}{\kern0pt}ops{\isachardot}{\kern0pt}gz{\isacharunderscore}{\kern0pt}tr}\ \isaconst{gzEq}\ \isaconst{gzMem}\ \isaconst{gzAll}\ \isavar{c}{\isacharparenright}{\kern0pt}}%
}%
\SNIP{Hybrids-Paper-Statements:thm:gzf-gx-consistency-transfer+1-0}{%
\isakeywordONE{thm}\isamarkupfalse%
\ gzf{\isacharunderscore}{\kern0pt}gx{\isacharunderscore}{\kern0pt}consistency{\isacharunderscore}{\kern0pt}transfer%
\isanewline%
}%
\SNIP{Hybrids-Paper-Statements:thm:gzf-gx-consistency-transfer+1-1}{%
\isa{{\isasymlbrakk}\isaconst{PSati}\ {\isasymin}\ \isavar{gp}{\isacharsemicolon}{\kern0pt}\ \isaconst{PInf}\ {\isasymin}\ \isavar{gp}{\isacharsemicolon}{\kern0pt}\ {\isasymAnd}\isabound{op}\ \isabound{ts}\ \isabound{g}{\isachardot}{\kern0pt}\ {\isasymlbrakk}\isabound{op}\ {\isasymin}\ \isavar{xops}{\isacharsemicolon}{\kern0pt}\ \isaconst{length}\ \isabound{ts}\ {\isacharequal}{\kern0pt}\ \isavar{xar}\ \isabound{op}{\isasymrbrakk}\ {\isasymLongrightarrow}\ \isabound{g}\ {\isasymdownharpoonleft}\ \isavar{XA}\ \isabound{op}\ \isabound{ts}\ {\isacharequal}{\kern0pt}\ \isavar{XA}\ \isabound{op}\ {\isacharparenleft}{\kern0pt}\isaconst{map}\ {\isacharparenleft}{\kern0pt}\isaconst{trm{\isacharunderscore}{\kern0pt}subf}\ \isabound{g}{\isacharparenright}{\kern0pt}\ \isabound{ts}{\isacharparenright}{\kern0pt}{\isacharsemicolon}{\kern0pt}\ {\isasymAnd}\isabound{op}\ \isabound{ts}{\isachardot}{\kern0pt}\ {\isasymlbrakk}\isabound{op}\ {\isasymin}\ \isavar{xops}{\isacharsemicolon}{\kern0pt}\ \isaconst{length}\ \isabound{ts}\ {\isacharequal}{\kern0pt}\ \isavar{xar}\ \isabound{op}{\isacharsemicolon}{\kern0pt}\ {\isasymAnd}\isabound{t}{\isachardot}{\kern0pt}\ \isabound{t}\ {\isasymin}\ \isaconst{set}\ \isabound{ts}\ {\isasymLongrightarrow}\ \isaconst{wftx}\ \isaconst{gzE}\ \isabound{t}{\isasymrbrakk}\ {\isasymLongrightarrow}\ \isaconst{wftx}\ \isaconst{gzE}\ {\isacharparenleft}{\kern0pt}\isavar{XA}\ \isabound{op}\ \isabound{ts}{\isacharparenright}{\kern0pt}{\isacharsemicolon}{\kern0pt}\ {\isasymAnd}\isabound{op}\ \isabound{ts}\ \isabound{i}{\isachardot}{\kern0pt}\ {\isasymlbrakk}\isabound{op}\ {\isasymin}\ \isavar{xops}{\isacharsemicolon}{\kern0pt}\ \isaconst{length}\ \isabound{ts}\ {\isacharequal}{\kern0pt}\ \isavar{xar}\ \isabound{op}{\isacharsemicolon}{\kern0pt}\ \isaconst{free}\ \isabound{i}\ {\isacharparenleft}{\kern0pt}\isavar{XA}\ \isabound{op}\ \isabound{ts}{\isacharparenright}{\kern0pt}{\isasymrbrakk}\ {\isasymLongrightarrow}\ {\isasymexists}\isabound{t}{\isasymin}\isaconst{set}\ \isabound{ts}{\isachardot}{\kern0pt}\ \isaconst{free}\ \isabound{i}\ \isabound{t}{\isacharsemicolon}{\kern0pt}\ {\isasymAnd}\isabound{{\isasymDelta}}\ \isabound{op}\ \isabound{ts}{\isachardot}{\kern0pt}\ {\isasymlbrakk}\isaconst{wfcW}\ {\isacharparenleft}{\kern0pt}\isaconst{wftx}\ \isaconst{gzE}{\isacharparenright}{\kern0pt}\ \isabound{{\isasymDelta}}{\isacharsemicolon}{\kern0pt}\ \isabound{op}\ {\isasymin}\ \isavar{xops}{\isacharsemicolon}{\kern0pt}\ \isaconst{length}\ \isabound{ts}\ {\isacharequal}{\kern0pt}\ \isavar{xar}\ \isabound{op}{\isacharsemicolon}{\kern0pt}\ {\isasymAnd}\isabound{t}{\isachardot}{\kern0pt}\ \isabound{t}\ {\isasymin}\ \isaconst{set}\ \isabound{ts}\ {\isasymLongrightarrow}\ \isaconst{gzf{\isacharunderscore}{\kern0pt}ent}\ \isavar{gp}\ \isabound{{\isasymDelta}}\ {\isacharparenleft}{\kern0pt}\isaconst{gzS}\ \isabound{t}{\isacharparenright}{\kern0pt}{\isasymrbrakk}\ {\isasymLongrightarrow}\ \isaconst{gzf{\isacharunderscore}{\kern0pt}ent}\ \isavar{gp}\ \isabound{{\isasymDelta}}\ {\isacharparenleft}{\kern0pt}\isavar{XA}\ \isabound{op}\ \isabound{ts}\ \isactrlbold B{\isacharparenright}{\kern0pt}{\isacharsemicolon}{\kern0pt}\ {\isasymAnd}\isabound{c{\isacharprime}{\kern0pt}}\ \isabound{{\isasymGamma}{\isacharprime}{\kern0pt}}\ \isabound{X{\isacharprime}{\kern0pt}}{\isachardot}{\kern0pt}\ {\isasymlbrakk}\isavar{AxE}\ \isabound{c{\isacharprime}{\kern0pt}}{\isacharsemicolon}{\kern0pt}\ \isaconst{zf{\isacharunderscore}{\kern0pt}syntax{\isachardot}{\kern0pt}zz{\isacharunderscore}{\kern0pt}xwf}\ {\isasymlbrace}\isaconst{roNot}{\isasymrbrace}\ {\isasymlbrace}\isaconst{roOr}{\isasymrbrace}\ {\isasymlbrace}\isaconst{roEq}{\isasymrbrace}\ {\isadigit{1}}{\isadigit{0}}\ {\isadigit{1}}{\isadigit{1}}\ \isavar{xops}\ \isavar{xar}\ \isabound{c{\isacharprime}{\kern0pt}}{\isacharsemicolon}{\kern0pt}\ {\isasymAnd}\isabound{i}{\isachardot}{\kern0pt}\ \isaconst{free}\ \isabound{i}\ \isabound{{\isasymGamma}{\isacharprime}{\kern0pt}}\ {\isasymLongrightarrow}\ \isabound{i}\ {\isacharbar}{\kern0pt}{\isasymin}{\isacharbar}{\kern0pt}\ \isabound{X{\isacharprime}{\kern0pt}}{\isacharsemicolon}{\kern0pt}\ {\isasymAnd}\isabound{i}{\isachardot}{\kern0pt}\ \isaconst{free}\ \isabound{i}\ \isabound{c{\isacharprime}{\kern0pt}}\ {\isasymLongrightarrow}\ \isabound{i}\ {\isacharbar}{\kern0pt}{\isasymin}{\isacharbar}{\kern0pt}\ \isabound{X{\isacharprime}{\kern0pt}}{\isasymrbrakk}\ {\isasymLongrightarrow}\ \isaconst{gzf{\isacharunderscore}{\kern0pt}ent}\ \isavar{gp}\ {\isacharparenleft}{\kern0pt}\isaconst{gset{\isacharunderscore}{\kern0pt}sigW{\isachardot}{\kern0pt}gzTh}\ \isaconst{gzS}\ \isabound{X{\isacharprime}{\kern0pt}}\ {\isacharbar}{\kern0pt}{\isasymunion}{\isacharbar}{\kern0pt}\ \isaconst{gset{\isacharunderscore}{\kern0pt}ops{\isachardot}{\kern0pt}gx{\isacharunderscore}{\kern0pt}tr}\ \isaconst{gzEq}\ \isaconst{gzMem}\ \isaconst{gzAll}\ \isavar{xops}\ \isavar{xar}\ \isavar{XA}\ {\isacharbar}{\kern0pt}{\isacharbackquote}{\kern0pt}{\isacharbar}{\kern0pt}\ \isabound{{\isasymGamma}{\isacharprime}{\kern0pt}}{\isacharparenright}{\kern0pt}\ {\isacharparenleft}{\kern0pt}\isaconst{gset{\isacharunderscore}{\kern0pt}ops{\isachardot}{\kern0pt}gx{\isacharunderscore}{\kern0pt}tr}\ \isaconst{gzEq}\ \isaconst{gzMem}\ \isaconst{gzAll}\ \isavar{xops}\ \isavar{xar}\ \isavar{XA}\ \isabound{c{\isacharprime}{\kern0pt}}{\isacharparenright}{\kern0pt}{\isacharsemicolon}{\kern0pt}\ \isaconst{prf{\isacharunderscore}{\kern0pt}derives{\isachardot}{\kern0pt}valid}\ {\isacharparenleft}{\kern0pt}\isaconst{gx{\isacharunderscore}{\kern0pt}zder}\ {\isacharparenleft}{\kern0pt}{\isasymlambda}{\isacharunderscore}{\kern0pt}{\isachardot}{\kern0pt}\ \isaconst{True}{\isacharparenright}{\kern0pt}\ {\isacharparenleft}{\kern0pt}{\isasymlambda}\isabound{c}{\isachardot}{\kern0pt}\ \isaconst{zf{\isacharunderscore}{\kern0pt}syntax{\isachardot}{\kern0pt}zf{\isacharunderscore}{\kern0pt}axiom}\ {\isasymlbrace}\isaconst{roNot}{\isasymrbrace}\ {\isasymlbrace}\isaconst{roOr}{\isasymrbrace}\ {\isasymlbrace}\isaconst{roEq}{\isasymrbrace}\ {\isadigit{1}}{\isadigit{0}}\ {\isadigit{1}}{\isadigit{1}}\ \isavar{wac}\ \isabound{c}\ {\isasymor}\ \isavar{AxE}\ \isabound{c}{\isacharparenright}{\kern0pt}{\isacharparenright}{\kern0pt}\ \isavar{P}{\isacharsemicolon}{\kern0pt}\ \isaconst{zf{\isacharunderscore}{\kern0pt}syntax{\isachardot}{\kern0pt}zz{\isacharunderscore}{\kern0pt}xwf{\isacharunderscore}{\kern0pt}prf}\ {\isasymlbrace}\isaconst{roNot}{\isasymrbrace}\ {\isasymlbrace}\isaconst{roOr}{\isasymrbrace}\ {\isasymlbrace}\isaconst{roEq}{\isasymrbrace}\ {\isadigit{1}}{\isadigit{0}}\ {\isadigit{1}}{\isadigit{1}}\ \isavar{xops}\ \isavar{xar}\ \isavar{P}{\isacharsemicolon}{\kern0pt}\ \isavar{P}\ {\isasymC}{\isasymlbrakk}{\isacharbraceleft}{\kern0pt}{\isacharbar}{\kern0pt}{\isacharbar}{\kern0pt}{\isacharbraceright}{\kern0pt}\ {\isasymturnstile}\ \isactrlbold {\isasymnot}\isactrlbold v\isactrlsub {\isadigit{0}}\ \isactrlbold {\isacharequal}{\kern0pt}\ \isactrlbold v\isactrlsub {\isadigit{0}}{\isasymrbrakk}{\isasymrbrakk}\ {\isasymLongrightarrow}\ \isaconst{gzf{\isacharunderscore}{\kern0pt}ent}\ \isavar{gp}\ {\isacharbraceleft}{\kern0pt}{\isacharbar}{\kern0pt}{\isacharbar}{\kern0pt}{\isacharbraceright}{\kern0pt}\ {\isacharparenleft}{\kern0pt}\isactrlbold {\isadigit{0}}\ \isactrlbold {\isacharequal}{\kern0pt}\ \isactrlbold {\isadigit{1}}{\isacharparenright}{\kern0pt}}%
}%
\SNIP{Hybrids-Paper-Statements:thm:gzf-gx-embed+1-0}{%
\isakeywordONE{thm}\isamarkupfalse%
\ gzf{\isacharunderscore}{\kern0pt}gx{\isacharunderscore}{\kern0pt}embed%
\isanewline%
}%
\SNIP{Hybrids-Paper-Statements:thm:gzf-gx-embed+1-1}{%
\isa{{\isasymlbrakk}\isaconst{PSati}\ {\isasymin}\ \isavar{gp}{\isacharsemicolon}{\kern0pt}\ \isaconst{PInf}\ {\isasymin}\ \isavar{gp}{\isacharsemicolon}{\kern0pt}\ {\isasymAnd}\isabound{op}\ \isabound{ts}\ \isabound{g}{\isachardot}{\kern0pt}\ {\isasymlbrakk}\isabound{op}\ {\isasymin}\ \isavar{xops}{\isacharsemicolon}{\kern0pt}\ \isaconst{length}\ \isabound{ts}\ {\isacharequal}{\kern0pt}\ \isavar{xar}\ \isabound{op}{\isasymrbrakk}\ {\isasymLongrightarrow}\ \isabound{g}\ {\isasymdownharpoonleft}\ \isavar{XA}\ \isabound{op}\ \isabound{ts}\ {\isacharequal}{\kern0pt}\ \isavar{XA}\ \isabound{op}\ {\isacharparenleft}{\kern0pt}\isaconst{map}\ {\isacharparenleft}{\kern0pt}\isaconst{trm{\isacharunderscore}{\kern0pt}subf}\ \isabound{g}{\isacharparenright}{\kern0pt}\ \isabound{ts}{\isacharparenright}{\kern0pt}{\isacharsemicolon}{\kern0pt}\ {\isasymAnd}\isabound{op}\ \isabound{ts}{\isachardot}{\kern0pt}\ {\isasymlbrakk}\isabound{op}\ {\isasymin}\ \isavar{xops}{\isacharsemicolon}{\kern0pt}\ \isaconst{length}\ \isabound{ts}\ {\isacharequal}{\kern0pt}\ \isavar{xar}\ \isabound{op}{\isacharsemicolon}{\kern0pt}\ {\isasymAnd}\isabound{t}{\isachardot}{\kern0pt}\ \isabound{t}\ {\isasymin}\ \isaconst{set}\ \isabound{ts}\ {\isasymLongrightarrow}\ \isaconst{wftx}\ \isaconst{gzE}\ \isabound{t}{\isasymrbrakk}\ {\isasymLongrightarrow}\ \isaconst{wftx}\ \isaconst{gzE}\ {\isacharparenleft}{\kern0pt}\isavar{XA}\ \isabound{op}\ \isabound{ts}{\isacharparenright}{\kern0pt}{\isacharsemicolon}{\kern0pt}\ {\isasymAnd}\isabound{op}\ \isabound{ts}\ \isabound{i}{\isachardot}{\kern0pt}\ {\isasymlbrakk}\isabound{op}\ {\isasymin}\ \isavar{xops}{\isacharsemicolon}{\kern0pt}\ \isaconst{length}\ \isabound{ts}\ {\isacharequal}{\kern0pt}\ \isavar{xar}\ \isabound{op}{\isacharsemicolon}{\kern0pt}\ \isaconst{free}\ \isabound{i}\ {\isacharparenleft}{\kern0pt}\isavar{XA}\ \isabound{op}\ \isabound{ts}{\isacharparenright}{\kern0pt}{\isasymrbrakk}\ {\isasymLongrightarrow}\ {\isasymexists}\isabound{t}{\isasymin}\isaconst{set}\ \isabound{ts}{\isachardot}{\kern0pt}\ \isaconst{free}\ \isabound{i}\ \isabound{t}{\isacharsemicolon}{\kern0pt}\ {\isasymAnd}\isabound{{\isasymDelta}}\ \isabound{op}\ \isabound{ts}{\isachardot}{\kern0pt}\ {\isasymlbrakk}\isaconst{wfcW}\ {\isacharparenleft}{\kern0pt}\isaconst{wftx}\ \isaconst{gzE}{\isacharparenright}{\kern0pt}\ \isabound{{\isasymDelta}}{\isacharsemicolon}{\kern0pt}\ \isabound{op}\ {\isasymin}\ \isavar{xops}{\isacharsemicolon}{\kern0pt}\ \isaconst{length}\ \isabound{ts}\ {\isacharequal}{\kern0pt}\ \isavar{xar}\ \isabound{op}{\isacharsemicolon}{\kern0pt}\ {\isasymAnd}\isabound{t}{\isachardot}{\kern0pt}\ \isabound{t}\ {\isasymin}\ \isaconst{set}\ \isabound{ts}\ {\isasymLongrightarrow}\ \isaconst{gzf{\isacharunderscore}{\kern0pt}ent}\ \isavar{gp}\ \isabound{{\isasymDelta}}\ {\isacharparenleft}{\kern0pt}\isaconst{gzS}\ \isabound{t}{\isacharparenright}{\kern0pt}{\isasymrbrakk}\ {\isasymLongrightarrow}\ \isaconst{gzf{\isacharunderscore}{\kern0pt}ent}\ \isavar{gp}\ \isabound{{\isasymDelta}}\ {\isacharparenleft}{\kern0pt}\isavar{XA}\ \isabound{op}\ \isabound{ts}\ \isactrlbold B{\isacharparenright}{\kern0pt}{\isacharsemicolon}{\kern0pt}\ {\isasymAnd}\isabound{c{\isacharprime}{\kern0pt}}\ \isabound{{\isasymGamma}{\isacharprime}{\kern0pt}}\ \isabound{X{\isacharprime}{\kern0pt}}{\isachardot}{\kern0pt}\ {\isasymlbrakk}\isavar{AxE}\ \isabound{c{\isacharprime}{\kern0pt}}{\isacharsemicolon}{\kern0pt}\ \isaconst{zf{\isacharunderscore}{\kern0pt}syntax{\isachardot}{\kern0pt}zz{\isacharunderscore}{\kern0pt}xwf}\ {\isasymlbrace}\isaconst{roNot}{\isasymrbrace}\ {\isasymlbrace}\isaconst{roOr}{\isasymrbrace}\ {\isasymlbrace}\isaconst{roEq}{\isasymrbrace}\ {\isadigit{1}}{\isadigit{0}}\ {\isadigit{1}}{\isadigit{1}}\ \isavar{xops}\ \isavar{xar}\ \isabound{c{\isacharprime}{\kern0pt}}{\isacharsemicolon}{\kern0pt}\ {\isasymAnd}\isabound{i}{\isachardot}{\kern0pt}\ \isaconst{free}\ \isabound{i}\ \isabound{{\isasymGamma}{\isacharprime}{\kern0pt}}\ {\isasymLongrightarrow}\ \isabound{i}\ {\isacharbar}{\kern0pt}{\isasymin}{\isacharbar}{\kern0pt}\ \isabound{X{\isacharprime}{\kern0pt}}{\isacharsemicolon}{\kern0pt}\ {\isasymAnd}\isabound{i}{\isachardot}{\kern0pt}\ \isaconst{free}\ \isabound{i}\ \isabound{c{\isacharprime}{\kern0pt}}\ {\isasymLongrightarrow}\ \isabound{i}\ {\isacharbar}{\kern0pt}{\isasymin}{\isacharbar}{\kern0pt}\ \isabound{X{\isacharprime}{\kern0pt}}{\isasymrbrakk}\ {\isasymLongrightarrow}\ \isaconst{gzf{\isacharunderscore}{\kern0pt}ent}\ \isavar{gp}\ {\isacharparenleft}{\kern0pt}\isaconst{gset{\isacharunderscore}{\kern0pt}sigW{\isachardot}{\kern0pt}gzTh}\ \isaconst{gzS}\ \isabound{X{\isacharprime}{\kern0pt}}\ {\isacharbar}{\kern0pt}{\isasymunion}{\isacharbar}{\kern0pt}\ \isaconst{gset{\isacharunderscore}{\kern0pt}ops{\isachardot}{\kern0pt}gx{\isacharunderscore}{\kern0pt}tr}\ \isaconst{gzEq}\ \isaconst{gzMem}\ \isaconst{gzAll}\ \isavar{xops}\ \isavar{xar}\ \isavar{XA}\ {\isacharbar}{\kern0pt}{\isacharbackquote}{\kern0pt}{\isacharbar}{\kern0pt}\ \isabound{{\isasymGamma}{\isacharprime}{\kern0pt}}{\isacharparenright}{\kern0pt}\ {\isacharparenleft}{\kern0pt}\isaconst{gset{\isacharunderscore}{\kern0pt}ops{\isachardot}{\kern0pt}gx{\isacharunderscore}{\kern0pt}tr}\ \isaconst{gzEq}\ \isaconst{gzMem}\ \isaconst{gzAll}\ \isavar{xops}\ \isavar{xar}\ \isavar{XA}\ \isabound{c{\isacharprime}{\kern0pt}}{\isacharparenright}{\kern0pt}{\isacharsemicolon}{\kern0pt}\ \isaconst{prf{\isacharunderscore}{\kern0pt}derives{\isachardot}{\kern0pt}valid}\ {\isacharparenleft}{\kern0pt}\isaconst{gx{\isacharunderscore}{\kern0pt}zder}\ {\isacharparenleft}{\kern0pt}{\isasymlambda}{\isacharunderscore}{\kern0pt}{\isachardot}{\kern0pt}\ \isaconst{True}{\isacharparenright}{\kern0pt}\ {\isacharparenleft}{\kern0pt}{\isasymlambda}\isabound{c}{\isachardot}{\kern0pt}\ \isaconst{zf{\isacharunderscore}{\kern0pt}syntax{\isachardot}{\kern0pt}zf{\isacharunderscore}{\kern0pt}axiom}\ {\isasymlbrace}\isaconst{roNot}{\isasymrbrace}\ {\isasymlbrace}\isaconst{roOr}{\isasymrbrace}\ {\isasymlbrace}\isaconst{roEq}{\isasymrbrace}\ {\isadigit{1}}{\isadigit{0}}\ {\isadigit{1}}{\isadigit{1}}\ \isavar{wac}\ \isabound{c}\ {\isasymor}\ \isavar{AxE}\ \isabound{c}{\isacharparenright}{\kern0pt}{\isacharparenright}{\kern0pt}\ \isavar{P}{\isacharsemicolon}{\kern0pt}\ \isaconst{zf{\isacharunderscore}{\kern0pt}syntax{\isachardot}{\kern0pt}zz{\isacharunderscore}{\kern0pt}xwf{\isacharunderscore}{\kern0pt}prf}\ {\isasymlbrace}\isaconst{roNot}{\isasymrbrace}\ {\isasymlbrace}\isaconst{roOr}{\isasymrbrace}\ {\isasymlbrace}\isaconst{roEq}{\isasymrbrace}\ {\isadigit{1}}{\isadigit{0}}\ {\isadigit{1}}{\isadigit{1}}\ \isavar{xops}\ \isavar{xar}\ \isavar{P}{\isacharsemicolon}{\kern0pt}\ \isavar{P}\ {\isasymC}{\isasymlbrakk}\isavar{{\isasymGamma}}\ {\isasymturnstile}\ \isavar{c}{\isasymrbrakk}{\isacharsemicolon}{\kern0pt}\ {\isasymAnd}\isabound{i}{\isachardot}{\kern0pt}\ \isaconst{free}\ \isabound{i}\ \isavar{{\isasymGamma}}\ {\isasymLongrightarrow}\ \isabound{i}\ {\isacharbar}{\kern0pt}{\isasymin}{\isacharbar}{\kern0pt}\ \isavar{X}{\isacharsemicolon}{\kern0pt}\ {\isasymAnd}\isabound{i}{\isachardot}{\kern0pt}\ \isaconst{free}\ \isabound{i}\ \isavar{c}\ {\isasymLongrightarrow}\ \isabound{i}\ {\isacharbar}{\kern0pt}{\isasymin}{\isacharbar}{\kern0pt}\ \isavar{X}{\isasymrbrakk}\ {\isasymLongrightarrow}\ \isaconst{gzf{\isacharunderscore}{\kern0pt}ent}\ \isavar{gp}\ {\isacharparenleft}{\kern0pt}\isaconst{gset{\isacharunderscore}{\kern0pt}sigW{\isachardot}{\kern0pt}gzTh}\ \isaconst{gzS}\ \isavar{X}\ {\isacharbar}{\kern0pt}{\isasymunion}{\isacharbar}{\kern0pt}\ \isaconst{gset{\isacharunderscore}{\kern0pt}ops{\isachardot}{\kern0pt}gx{\isacharunderscore}{\kern0pt}tr}\ \isaconst{gzEq}\ \isaconst{gzMem}\ \isaconst{gzAll}\ \isavar{xops}\ \isavar{xar}\ \isavar{XA}\ {\isacharbar}{\kern0pt}{\isacharbackquote}{\kern0pt}{\isacharbar}{\kern0pt}\ \isavar{{\isasymGamma}}{\isacharparenright}{\kern0pt}\ {\isacharparenleft}{\kern0pt}\isaconst{gset{\isacharunderscore}{\kern0pt}ops{\isachardot}{\kern0pt}gx{\isacharunderscore}{\kern0pt}tr}\ \isaconst{gzEq}\ \isaconst{gzMem}\ \isaconst{gzAll}\ \isavar{xops}\ \isavar{xar}\ \isavar{XA}\ \isavar{c}{\isacharparenright}{\kern0pt}}%
}%
\SNIP{Hybrids-Paper-Statements:thm:gzf-gzfW+1-0}{%
\isakeywordONE{thm}\isamarkupfalse%
\ gzf{\isacharunderscore}{\kern0pt}gzfW%
\isanewline%
}%
\SNIP{Hybrids-Paper-Statements:thm:gzf-gzfW+1-1}{%
\isa{{\isasymlbrakk}\isaconst{PSati}\ {\isasymin}\ \isavar{gp}{\isacharsemicolon}{\kern0pt}\ \isaconst{PInf}\ {\isasymin}\ \isavar{gp}{\isasymrbrakk}\ {\isasymLongrightarrow}\ \isaconst{gzfW}\ \isaconst{gzS}\ \isaconst{gzEq}\ \isaconst{gzMem}\ \isaconst{gzAll}\ {\isacharparenleft}{\kern0pt}\isaconst{wftx}\ \isaconst{gzE}{\isacharparenright}{\kern0pt}\ {\isacharparenleft}{\kern0pt}\isaconst{hstepx}\ \isaconst{gzE}{\isacharparenright}{\kern0pt}\ {\isacharparenleft}{\kern0pt}\isaconst{gzf{\isacharunderscore}{\kern0pt}ent}\ \isavar{gp}{\isacharparenright}{\kern0pt}\ \isaconst{gzEmp}\ \isaconst{gzPair}\ \isaconst{gzUni}\ \isaconst{gzPow}\ \isaconst{gzSep}\ \isaconst{gzRep}\ \isaconst{gzCh}\ \isaconst{gzOmg}}%
}%
\SNIP{Hybrids-Paper-Statements:thm:gzf-gzfW-fin+1-0}{%
\isakeywordONE{thm}\isamarkupfalse%
\ gzf{\isacharunderscore}{\kern0pt}gzfW{\isacharunderscore}{\kern0pt}fin%
\isanewline%
}%
\SNIP{Hybrids-Paper-Statements:thm:gzf-gzfW-fin+1-1}{%
\isa{\isaconst{PSati}\ {\isasymin}\ \isavar{gp}\ {\isasymLongrightarrow}\ \isaconst{gzfW{\isacharunderscore}{\kern0pt}fin}\ \isaconst{gzS}\ \isaconst{gzEq}\ \isaconst{gzMem}\ \isaconst{gzAll}\ {\isacharparenleft}{\kern0pt}\isaconst{wftx}\ \isaconst{gzE}{\isacharparenright}{\kern0pt}\ {\isacharparenleft}{\kern0pt}\isaconst{hstepx}\ \isaconst{gzE}{\isacharparenright}{\kern0pt}\ {\isacharparenleft}{\kern0pt}\isaconst{gzf{\isacharunderscore}{\kern0pt}ent}\ \isavar{gp}{\isacharparenright}{\kern0pt}\ \isaconst{gzEmp}\ \isaconst{gzPair}\ \isaconst{gzUni}\ \isaconst{gzPow}\ \isaconst{gzSep}\ \isaconst{gzRep}\ \isaconst{gzCh}}%
}%
\SNIP{Hybrids-Paper-Statements:thm:gzf-inf+1-0}{%
\isakeywordONE{thm}\isamarkupfalse%
\ gzf{\isacharunderscore}{\kern0pt}inf%
\isanewline%
}%
\SNIP{Hybrids-Paper-Statements:thm:gzf-inf+1-1}{%
\isa{\isaconst{PInf}\ {\isasymin}\ \isavar{gp}\ {\isasymLongrightarrow}\ \isaconst{gsetW{\isacharunderscore}{\kern0pt}inf}\ \isaconst{gzS}\ \isaconst{gzEq}\ \isaconst{gzMem}\ \isaconst{gzAll}\ {\isacharparenleft}{\kern0pt}\isaconst{wftx}\ \isaconst{gzE}{\isacharparenright}{\kern0pt}\ {\isacharparenleft}{\kern0pt}\isaconst{hstepx}\ \isaconst{gzE}{\isacharparenright}{\kern0pt}\ {\isacharparenleft}{\kern0pt}\isaconst{gzf{\isacharunderscore}{\kern0pt}ent}\ \isavar{gp}{\isacharparenright}{\kern0pt}\ \isaconst{gzEmp}\ \isaconst{gzPair}\ \isaconst{gzUni}\ \isaconst{gzOmg}}%
}%
\SNIP{Hybrids-Paper-Statements:thm:gzf-pair+1-0}{%
\isakeywordONE{thm}\isamarkupfalse%
\ gzf{\isacharunderscore}{\kern0pt}pair%
\isanewline%
}%
\SNIP{Hybrids-Paper-Statements:thm:gzf-pair+1-1}{%
\isa{\isaconst{gsetW{\isacharunderscore}{\kern0pt}pair}\ \isaconst{gzS}\ \isaconst{gzEq}\ \isaconst{gzMem}\ \isaconst{gzAll}\ {\isacharparenleft}{\kern0pt}\isaconst{wftx}\ \isaconst{gzE}{\isacharparenright}{\kern0pt}\ {\isacharparenleft}{\kern0pt}\isaconst{hstepx}\ \isaconst{gzE}{\isacharparenright}{\kern0pt}\ {\isacharparenleft}{\kern0pt}\isaconst{gzf{\isacharunderscore}{\kern0pt}ent}\ \isavar{gp}{\isacharparenright}{\kern0pt}\ \isaconst{gzPair}}%
}%
\SNIP{Hybrids-Paper-Statements:thm:gzf-pow+1-0}{%
\isakeywordONE{thm}\isamarkupfalse%
\ gzf{\isacharunderscore}{\kern0pt}pow%
\isanewline%
}%
\SNIP{Hybrids-Paper-Statements:thm:gzf-pow+1-1}{%
\isa{\isaconst{gsetW{\isacharunderscore}{\kern0pt}pow}\ \isaconst{gzS}\ \isaconst{gzEq}\ \isaconst{gzMem}\ \isaconst{gzAll}\ {\isacharparenleft}{\kern0pt}\isaconst{wftx}\ \isaconst{gzE}{\isacharparenright}{\kern0pt}\ {\isacharparenleft}{\kern0pt}\isaconst{hstepx}\ \isaconst{gzE}{\isacharparenright}{\kern0pt}\ {\isacharparenleft}{\kern0pt}\isaconst{gzf{\isacharunderscore}{\kern0pt}ent}\ \isavar{gp}{\isacharparenright}{\kern0pt}\ \isaconst{gzPow}}%
}%
\SNIP{Hybrids-Paper-Statements:thm:gzf-rep+1-0}{%
\isakeywordONE{thm}\isamarkupfalse%
\ gzf{\isacharunderscore}{\kern0pt}rep%
\isanewline%
}%
\SNIP{Hybrids-Paper-Statements:thm:gzf-rep+1-1}{%
\isa{\isaconst{gsetW{\isacharunderscore}{\kern0pt}rep}\ \isaconst{gzS}\ \isaconst{gzEq}\ \isaconst{gzMem}\ \isaconst{gzAll}\ {\isacharparenleft}{\kern0pt}\isaconst{wftx}\ \isaconst{gzE}{\isacharparenright}{\kern0pt}\ {\isacharparenleft}{\kern0pt}\isaconst{hstepx}\ \isaconst{gzE}{\isacharparenright}{\kern0pt}\ {\isacharparenleft}{\kern0pt}\isaconst{gzf{\isacharunderscore}{\kern0pt}ent}\ \isavar{gp}{\isacharparenright}{\kern0pt}\ \isaconst{gzRep}}%
}%
\SNIP{Hybrids-Paper-Statements:thm:gzf-rep-inst+1-0}{%
\isakeywordONE{thm}\isamarkupfalse%
\ gzf{\isacharunderscore}{\kern0pt}rep{\isacharunderscore}{\kern0pt}inst%
\isanewline%
}%
\SNIP{Hybrids-Paper-Statements:thm:gzf-rep-inst+1-1}{%
\isa{{\isasymlbrakk}\isaconst{PSati}\ {\isasymin}\ \isavar{gp}{\isacharsemicolon}{\kern0pt}\ \isaconst{wfcW}\ {\isacharparenleft}{\kern0pt}\isaconst{wftx}\ \isaconst{gzE}{\isacharparenright}{\kern0pt}\ \isavar{{\isasymGamma}}{\isacharsemicolon}{\kern0pt}\ \isaconst{gset{\isacharunderscore}{\kern0pt}ops{\isachardot}{\kern0pt}pure{\isacharunderscore}{\kern0pt}fm}\ \isaconst{gzEq}\ \isaconst{gzMem}\ \isaconst{gzAll}\ {\isacharparenleft}{\kern0pt}\isaconst{Suc}\ {\isacharparenleft}{\kern0pt}\isaconst{Suc}\ \isavar{k}{\isacharparenright}{\kern0pt}{\isacharparenright}{\kern0pt}\ \isavar{{\isasympsi}}{\isacharsemicolon}{\kern0pt}\ {\isasymAnd}\isabound{i}{\isachardot}{\kern0pt}\ \isabound{i}\ {\isacharless}{\kern0pt}\ \isavar{k}\ {\isasymLongrightarrow}\ \isaconst{gzS}\ {\isacharparenleft}{\kern0pt}\isaconst{trmVar}\ \isabound{i}{\isacharparenright}{\kern0pt}\ {\isacharbar}{\kern0pt}{\isasymin}{\isacharbar}{\kern0pt}\ \isavar{{\isasymGamma}}{\isasymrbrakk}\ {\isasymLongrightarrow}\ \isaconst{gzf{\isacharunderscore}{\kern0pt}ent}\ \isavar{gp}\ \isavar{{\isasymGamma}}\ {\isacharparenleft}{\kern0pt}\isaconst{gset{\isacharunderscore}{\kern0pt}ops{\isachardot}{\kern0pt}gz{\isacharunderscore}{\kern0pt}rep{\isacharunderscore}{\kern0pt}tau}\ \isaconst{gzEq}\ \isaconst{gzMem}\ \isaconst{gzAll}\ \isavar{{\isasympsi}}{\isacharparenright}{\kern0pt}}%
}%
\SNIP{Hybrids-Paper-Statements:thm:gzf-sep+1-0}{%
\isakeywordONE{thm}\isamarkupfalse%
\ gzf{\isacharunderscore}{\kern0pt}sep%
\isanewline%
}%
\SNIP{Hybrids-Paper-Statements:thm:gzf-sep+1-1}{%
\isa{\isaconst{gsetW{\isacharunderscore}{\kern0pt}sep}\ \isaconst{gzS}\ \isaconst{gzEq}\ \isaconst{gzMem}\ \isaconst{gzAll}\ {\isacharparenleft}{\kern0pt}\isaconst{wftx}\ \isaconst{gzE}{\isacharparenright}{\kern0pt}\ {\isacharparenleft}{\kern0pt}\isaconst{hstepx}\ \isaconst{gzE}{\isacharparenright}{\kern0pt}\ {\isacharparenleft}{\kern0pt}\isaconst{gzf{\isacharunderscore}{\kern0pt}ent}\ \isavar{gp}{\isacharparenright}{\kern0pt}\ \isaconst{gzSep}}%
}%
\SNIP{Hybrids-Paper-Statements:thm:gzf-union+1-0}{%
\isakeywordONE{thm}\isamarkupfalse%
\ gzf{\isacharunderscore}{\kern0pt}union%
\isanewline%
}%
\SNIP{Hybrids-Paper-Statements:thm:gzf-union+1-1}{%
\isa{\isaconst{gsetW{\isacharunderscore}{\kern0pt}union}\ \isaconst{gzS}\ \isaconst{gzEq}\ \isaconst{gzMem}\ \isaconst{gzAll}\ {\isacharparenleft}{\kern0pt}\isaconst{wftx}\ \isaconst{gzE}{\isacharparenright}{\kern0pt}\ {\isacharparenleft}{\kern0pt}\isaconst{hstepx}\ \isaconst{gzE}{\isacharparenright}{\kern0pt}\ {\isacharparenleft}{\kern0pt}\isaconst{gzf{\isacharunderscore}{\kern0pt}ent}\ \isavar{gp}{\isacharparenright}{\kern0pt}\ \isaconst{gzUni}}%
}%
\SNIP{Hybrids-Paper-Statements:thm:gzf-wff+1-0}{%
\isakeywordONE{thm}\isamarkupfalse%
\ gzf{\isacharunderscore}{\kern0pt}wff%
\isanewline%
}%
\SNIP{Hybrids-Paper-Statements:thm:gzf-wff+1-1}{%
\isa{\isaconst{gzf{\isacharunderscore}{\kern0pt}ent}\ \isavar{gp}\ \isavar{{\isasymGamma}}\ \isavar{c}\ {\isasymLongrightarrow}\ \isaconst{wftx}\ \isaconst{gzE}\ \isavar{c}}%
}%
\SNIP{Hybrids-Paper-Statements:thm:gzf-zf-embed-fin+1-0}{%
\isakeywordONE{thm}\isamarkupfalse%
\ gzf{\isacharunderscore}{\kern0pt}zf{\isacharunderscore}{\kern0pt}embed{\isacharunderscore}{\kern0pt}fin%
\isanewline%
}%
\SNIP{Hybrids-Paper-Statements:thm:gzf-zf-embed-fin+1-1}{%
\isa{{\isasymlbrakk}\isaconst{PSati}\ {\isasymin}\ \isavar{gp}{\isacharsemicolon}{\kern0pt}\ \isaconst{prf{\isacharunderscore}{\kern0pt}derives{\isachardot}{\kern0pt}valid}\ {\isacharparenleft}{\kern0pt}\isaconst{gz{\isacharunderscore}{\kern0pt}zder}\ {\isacharparenleft}{\kern0pt}{\isasymlambda}{\isacharunderscore}{\kern0pt}{\isachardot}{\kern0pt}\ \isaconst{True}{\isacharparenright}{\kern0pt}\ {\isacharparenleft}{\kern0pt}{\isasymlambda}\isabound{c}{\isachardot}{\kern0pt}\ \isabound{c}\ {\isasymnoteq}\ \isaconst{zf{\isacharunderscore}{\kern0pt}syntax{\isachardot}{\kern0pt}zf{\isacharunderscore}{\kern0pt}inf}\ {\isasymlbrace}\isaconst{roNot}{\isasymrbrace}\ {\isasymlbrace}\isaconst{roOr}{\isasymrbrace}\ {\isasymlbrace}\isaconst{roEq}{\isasymrbrace}\ {\isadigit{1}}{\isadigit{0}}\ {\isadigit{1}}{\isadigit{1}}{\isacharparenright}{\kern0pt}\ \isavar{wac}{\isacharparenright}{\kern0pt}\ \isavar{P}{\isacharsemicolon}{\kern0pt}\ \isaconst{zf{\isacharunderscore}{\kern0pt}syntax{\isachardot}{\kern0pt}zz{\isacharunderscore}{\kern0pt}zwf{\isacharunderscore}{\kern0pt}prf}\ {\isasymlbrace}\isaconst{roNot}{\isasymrbrace}\ {\isasymlbrace}\isaconst{roOr}{\isasymrbrace}\ {\isasymlbrace}\isaconst{roEq}{\isasymrbrace}\ {\isadigit{1}}{\isadigit{0}}\ {\isadigit{1}}{\isadigit{1}}\ \isavar{P}{\isacharsemicolon}{\kern0pt}\ \isavar{P}\ {\isasymC}{\isasymlbrakk}\isavar{{\isasymGamma}}\ {\isasymturnstile}\ \isavar{c}{\isasymrbrakk}{\isacharsemicolon}{\kern0pt}\ {\isasymAnd}\isabound{i}{\isachardot}{\kern0pt}\ \isaconst{free}\ \isabound{i}\ \isavar{{\isasymGamma}}\ {\isasymLongrightarrow}\ \isabound{i}\ {\isacharbar}{\kern0pt}{\isasymin}{\isacharbar}{\kern0pt}\ \isavar{X}{\isacharsemicolon}{\kern0pt}\ {\isasymAnd}\isabound{i}{\isachardot}{\kern0pt}\ \isaconst{free}\ \isabound{i}\ \isavar{c}\ {\isasymLongrightarrow}\ \isabound{i}\ {\isacharbar}{\kern0pt}{\isasymin}{\isacharbar}{\kern0pt}\ \isavar{X}{\isasymrbrakk}\ {\isasymLongrightarrow}\ \isaconst{gzf{\isacharunderscore}{\kern0pt}ent}\ \isavar{gp}\ {\isacharparenleft}{\kern0pt}\isaconst{gset{\isacharunderscore}{\kern0pt}sigW{\isachardot}{\kern0pt}gzTh}\ \isaconst{gzS}\ \isavar{X}\ {\isacharbar}{\kern0pt}{\isasymunion}{\isacharbar}{\kern0pt}\ \isaconst{gset{\isacharunderscore}{\kern0pt}ops{\isachardot}{\kern0pt}gz{\isacharunderscore}{\kern0pt}tr}\ \isaconst{gzEq}\ \isaconst{gzMem}\ \isaconst{gzAll}\ {\isacharbar}{\kern0pt}{\isacharbackquote}{\kern0pt}{\isacharbar}{\kern0pt}\ \isavar{{\isasymGamma}}{\isacharparenright}{\kern0pt}\ {\isacharparenleft}{\kern0pt}\isaconst{gset{\isacharunderscore}{\kern0pt}ops{\isachardot}{\kern0pt}gz{\isacharunderscore}{\kern0pt}tr}\ \isaconst{gzEq}\ \isaconst{gzMem}\ \isaconst{gzAll}\ \isavar{c}{\isacharparenright}{\kern0pt}}%
}%
\SNIP{Hybrids-Paper-Statements:thm:gzms-bsub+1-0}{%
\isakeywordONE{thm}\isamarkupfalse%
\ gzms{\isacharunderscore}{\kern0pt}bsub%
\isanewline%
}%
\SNIP{Hybrids-Paper-Statements:thm:gzms-bsub+1-1}{%
\isa{\isaconst{bsub}\ \isavar{x}\ {\isacharparenleft}{\kern0pt}\isaconst{subf{\isacharunderscore}{\kern0pt}lift}\ {\isadigit{0}}\ {\isadigit{1}}\ {\isacharparenleft}{\kern0pt}\isaconst{gzms}\ \isavar{ts}{\isacharparenright}{\kern0pt}\ {\isasymdownharpoonleft}\ \isavar{b}{\isacharparenright}{\kern0pt}\ {\isacharequal}{\kern0pt}\ \isaconst{gzms}\ {\isacharparenleft}{\kern0pt}\isavar{x}\ {\isacharhash}{\kern0pt}\ \isavar{ts}{\isacharparenright}{\kern0pt}\ {\isasymdownharpoonleft}\ \isavar{b}}%
}%
\SNIP{Hybrids-Paper-Statements:thm:gzthm-em+1-0}{%
\isakeywordONE{thm}\isamarkupfalse%
\ gzthm{\isacharunderscore}{\kern0pt}em%
\isanewline%
}%
\SNIP{Hybrids-Paper-Statements:thm:gzthm-em+1-1}{%
\isa{{\isasymlbrakk}\isaconst{gzwfC}\ \isavar{{\isasymGamma}}{\isacharsemicolon}{\kern0pt}\ \isaconst{zf{\isacharunderscore}{\kern0pt}syntax{\isachardot}{\kern0pt}zz{\isacharunderscore}{\kern0pt}zwf}\ {\isasymlbrace}\isaconst{roNot}{\isasymrbrace}\ {\isasymlbrace}\isaconst{roOr}{\isasymrbrace}\ {\isasymlbrace}\isaconst{roEq}{\isasymrbrace}\ {\isadigit{1}}{\isadigit{0}}\ {\isadigit{1}}{\isadigit{1}}\ \isavar{{\isasymphi}}{\isasymrbrakk}\ {\isasymLongrightarrow}\ \isaconst{gzthm}\ \isavar{wac}\ \isavar{{\isasymGamma}}\ {\isacharparenleft}{\kern0pt}\isavar{{\isasymphi}}\ \isactrlbold {\isasymor}\ \isactrlbold {\isasymnot}\isavar{{\isasymphi}}{\isacharparenright}{\kern0pt}}%
}%
\SNIP{Hybrids-Paper-Statements:thm:gzthm-ren+1-0}{%
\isakeywordONE{thm}\isamarkupfalse%
\ gzthm{\isacharunderscore}{\kern0pt}ren%
\isanewline%
}%
\SNIP{Hybrids-Paper-Statements:thm:gzthm-ren+1-1}{%
\isa{\isaconst{gzthm}\ \isavar{wac}\ \isavar{{\isasymGamma}}\ \isavar{c}\ {\isasymLongrightarrow}\ \isaconst{gzthm}\ \isavar{wac}\ {\isacharparenleft}{\kern0pt}\isaconst{zri{\isacharunderscore}{\kern0pt}sgT}\ \isavar{p}\ \isavar{k}\ \isavar{q}\ \isavar{d}\ {\isasymdownharpoonleft}\ \isavar{{\isasymGamma}}{\isacharparenright}{\kern0pt}\ {\isacharparenleft}{\kern0pt}\isaconst{zri{\isacharunderscore}{\kern0pt}sgT}\ \isavar{p}\ \isavar{k}\ \isavar{q}\ \isavar{d}\ {\isasymdownharpoonleft}\ \isavar{c}{\isacharparenright}{\kern0pt}}%
}%
\SNIP{Hybrids-Paper-Statements:thm:gzthm-wk+1-0}{%
\isakeywordONE{thm}\isamarkupfalse%
\ gzthm{\isacharunderscore}{\kern0pt}wk%
\isanewline%
}%
\SNIP{Hybrids-Paper-Statements:thm:gzthm-wk+1-1}{%
\isa{{\isasymlbrakk}\isaconst{gzthm}\ \isavar{wac}\ \isavar{{\isasymGamma}{\isadigit{1}}{\isachardot}{\kern0pt}{\isadigit{0}}}\ \isavar{c}{\isacharsemicolon}{\kern0pt}\ \isavar{{\isasymGamma}{\isadigit{1}}{\isachardot}{\kern0pt}{\isadigit{0}}}\ {\isacharbar}{\kern0pt}{\isasymsubseteq}{\isacharbar}{\kern0pt}\ \isavar{{\isasymGamma}}{\isacharsemicolon}{\kern0pt}\ \isaconst{gzwfC}\ \isavar{{\isasymGamma}}{\isasymrbrakk}\ {\isasymLongrightarrow}\ \isaconst{gzthm}\ \isavar{wac}\ \isavar{{\isasymGamma}}\ \isavar{c}}%
}%
\SNIP{Hybrids-Paper-Statements:thm:gzwf-induct+1-0}{%
\isakeywordONE{thm}\isamarkupfalse%
\ gzwf{\isacharunderscore}{\kern0pt}induct%
\isanewline%
}%
\SNIP{Hybrids-Paper-Statements:thm:gzwf-induct+1-1}{%
\isa{{\isasymlbrakk}\isaconst{zf{\isacharunderscore}{\kern0pt}syntax{\isachardot}{\kern0pt}zz{\isacharunderscore}{\kern0pt}zwf}\ {\isasymlbrace}\isaconst{roNot}{\isasymrbrace}\ {\isasymlbrace}\isaconst{roOr}{\isasymrbrace}\ {\isasymlbrace}\isaconst{roEq}{\isasymrbrace}\ {\isadigit{1}}{\isadigit{0}}\ {\isadigit{1}}{\isadigit{1}}\ \isavar{{\isasymphi}}{\isacharsemicolon}{\kern0pt}\ {\isasymAnd}\isabound{p}\ \isabound{q}{\isachardot}{\kern0pt}\ \isavar{P}\ {\isacharparenleft}{\kern0pt}\isaconst{trm{\isacharunderscore}{\kern0pt}rel{\isadigit{2}}{\isacharunderscore}{\kern0pt}prim{\isachardot}{\kern0pt}trmRel}\ {\isadigit{1}}{\isadigit{0}}\ {\isacharparenleft}{\kern0pt}\isaconst{trmVar}\ \isabound{p}{\isacharparenright}{\kern0pt}\ {\isacharparenleft}{\kern0pt}\isaconst{trmVar}\ \isabound{q}{\isacharparenright}{\kern0pt}{\isacharparenright}{\kern0pt}{\isacharsemicolon}{\kern0pt}\ {\isasymAnd}\isabound{p}\ \isabound{q}{\isachardot}{\kern0pt}\ \isavar{P}\ {\isacharparenleft}{\kern0pt}\isaconst{trmVar}\ \isabound{p}\ \isactrlbold {\isacharequal}{\kern0pt}\ \isaconst{trmVar}\ \isabound{q}{\isacharparenright}{\kern0pt}{\isacharsemicolon}{\kern0pt}\ {\isasymAnd}\isabound{a}{\isachardot}{\kern0pt}\ {\isasymlbrakk}\isaconst{zf{\isacharunderscore}{\kern0pt}syntax{\isachardot}{\kern0pt}zz{\isacharunderscore}{\kern0pt}zwf}\ {\isasymlbrace}\isaconst{roNot}{\isasymrbrace}\ {\isasymlbrace}\isaconst{roOr}{\isasymrbrace}\ {\isasymlbrace}\isaconst{roEq}{\isasymrbrace}\ {\isadigit{1}}{\isadigit{0}}\ {\isadigit{1}}{\isadigit{1}}\ \isabound{a}{\isacharsemicolon}{\kern0pt}\ \isavar{P}\ \isabound{a}{\isasymrbrakk}\ {\isasymLongrightarrow}\ \isavar{P}\ {\isacharparenleft}{\kern0pt}\isactrlbold {\isasymnot}\isabound{a}{\isacharparenright}{\kern0pt}{\isacharsemicolon}{\kern0pt}\ {\isasymAnd}\isabound{a}\ \isabound{b}{\isachardot}{\kern0pt}\ {\isasymlbrakk}\isaconst{zf{\isacharunderscore}{\kern0pt}syntax{\isachardot}{\kern0pt}zz{\isacharunderscore}{\kern0pt}zwf}\ {\isasymlbrace}\isaconst{roNot}{\isasymrbrace}\ {\isasymlbrace}\isaconst{roOr}{\isasymrbrace}\ {\isasymlbrace}\isaconst{roEq}{\isasymrbrace}\ {\isadigit{1}}{\isadigit{0}}\ {\isadigit{1}}{\isadigit{1}}\ \isabound{a}{\isacharsemicolon}{\kern0pt}\ \isaconst{zf{\isacharunderscore}{\kern0pt}syntax{\isachardot}{\kern0pt}zz{\isacharunderscore}{\kern0pt}zwf}\ {\isasymlbrace}\isaconst{roNot}{\isasymrbrace}\ {\isasymlbrace}\isaconst{roOr}{\isasymrbrace}\ {\isasymlbrace}\isaconst{roEq}{\isasymrbrace}\ {\isadigit{1}}{\isadigit{0}}\ {\isadigit{1}}{\isadigit{1}}\ \isabound{b}{\isacharsemicolon}{\kern0pt}\ \isavar{P}\ \isabound{a}{\isacharsemicolon}{\kern0pt}\ \isavar{P}\ \isabound{b}{\isasymrbrakk}\ {\isasymLongrightarrow}\ \isavar{P}\ {\isacharparenleft}{\kern0pt}\isabound{a}\ \isactrlbold {\isasymor}\ \isabound{b}{\isacharparenright}{\kern0pt}{\isacharsemicolon}{\kern0pt}\ {\isasymAnd}\isabound{b}{\isachardot}{\kern0pt}\ {\isasymlbrakk}\isaconst{zf{\isacharunderscore}{\kern0pt}syntax{\isachardot}{\kern0pt}zz{\isacharunderscore}{\kern0pt}zwf}\ {\isasymlbrace}\isaconst{roNot}{\isasymrbrace}\ {\isasymlbrace}\isaconst{roOr}{\isasymrbrace}\ {\isasymlbrace}\isaconst{roEq}{\isasymrbrace}\ {\isadigit{1}}{\isadigit{0}}\ {\isadigit{1}}{\isadigit{1}}\ \isabound{b}{\isacharsemicolon}{\kern0pt}\ \isavar{P}\ \isabound{b}{\isasymrbrakk}\ {\isasymLongrightarrow}\ \isavar{P}\ {\isacharparenleft}{\kern0pt}\isaconst{trm{\isacharunderscore}{\kern0pt}all{\isacharunderscore}{\kern0pt}prim{\isachardot}{\kern0pt}trmAll}\ {\isadigit{1}}{\isadigit{1}}\ \isabound{b}{\isacharparenright}{\kern0pt}{\isasymrbrakk}\ {\isasymLongrightarrow}\ \isavar{P}\ \isavar{{\isasymphi}}}%
}%
\SNIP{Hybrids-Paper-Statements:thm:hs-beta+1-0}{%
\isakeywordONE{thm}\isamarkupfalse%
\ hs{\isacharunderscore}{\kern0pt}beta%
\isanewline%
}%
\SNIP{Hybrids-Paper-Statements:thm:hs-beta+1-1}{%
\isa{\isaconst{wft}\ \isavar{t}\ {\isasymLongrightarrow}\ \isaconst{hstep}\ {\isacharparenleft}{\kern0pt}{\isacharparenleft}{\kern0pt}\isactrlbold {\isasymlambda}\isavar{b}{\isacharparenright}{\kern0pt}\ \isactrlbold {\isasymcdot}\ \isavar{t}{\isacharparenright}{\kern0pt}\ {\isacharparenleft}{\kern0pt}\isaconst{bsub}\ \isavar{t}\ \isavar{b}{\isacharparenright}{\kern0pt}}%
}%
\SNIP{Hybrids-Paper-Statements:thm:hstep-hstepx+1-0}{%
\isakeywordONE{thm}\isamarkupfalse%
\ hstep{\isacharunderscore}{\kern0pt}hstepx%
\isanewline%
}%
\SNIP{Hybrids-Paper-Statements:thm:hstep-hstepx+1-1}{%
\isa{\isaconst{hstep}\ \isavar{c}\ \isavar{c{\isacharprime}{\kern0pt}}\ {\isasymLongrightarrow}\ \isaconst{hstepx}\ \isavar{E}\ \isavar{c}\ \isavar{c{\isacharprime}{\kern0pt}}}%
}%
\SNIP{Hybrids-Paper-Statements:thm:rim-decode+1-0}{%
\isakeywordONE{thm}\isamarkupfalse%
\ rim{\isacharunderscore}{\kern0pt}decode%
\isanewline%
}%
\SNIP{Hybrids-Paper-Statements:thm:rim-decode+1-1}{%
\isa{\isaconst{rim{\isacharunderscore}{\kern0pt}hyp}\ \isavar{imp}\ {\isacharparenleft}{\kern0pt}\isaconst{rim{\isacharunderscore}{\kern0pt}Dc}\ {\isacharparenleft}{\kern0pt}\isaconst{gms{\isacharunderscore}{\kern0pt}subT}\ \isavar{{\isasymtau}}\ \isavar{A}{\isacharparenright}{\kern0pt}{\isacharparenright}{\kern0pt}\ \isaconst{gmsV}\ {\isacharparenleft}{\kern0pt}\isaconst{map}\ {\isacharparenleft}{\kern0pt}\isaconst{rga{\isachardot}{\kern0pt}cmLk}\ \isavar{{\isasymrho}}{\isacharparenright}{\kern0pt}\ {\isacharparenleft}{\kern0pt}\isaconst{rim{\isacharunderscore}{\kern0pt}U}\ {\isacharparenleft}{\kern0pt}\isaconst{gms{\isacharunderscore}{\kern0pt}subT}\ \isavar{{\isasymtau}}\ \isavar{A}{\isacharparenright}{\kern0pt}{\isacharparenright}{\kern0pt}{\isacharparenright}{\kern0pt}\ \isavar{x}\ \isavar{x{\isacharprime}{\kern0pt}}\ \isavar{w}\ {\isacharequal}{\kern0pt}\ \isaconst{rim{\isacharunderscore}{\kern0pt}hyp}\ \isavar{imp}\ \isavar{A}\ \isavar{{\isasymtau}}\ \isavar{{\isasymrho}}\ \isavar{x}\ \isavar{x{\isacharprime}{\kern0pt}}\ \isavar{w}}%
}%
\SNIP{Hybrids-Paper-Statements:thm:rim-hyp-agree+1-0}{%
\isakeywordONE{thm}\isamarkupfalse%
\ rim{\isacharunderscore}{\kern0pt}hyp{\isacharunderscore}{\kern0pt}agree%
\isanewline%
}%
\SNIP{Hybrids-Paper-Statements:thm:rim-hyp-agree+1-1}{%
\isa{{\isasymforall}\isabound{j}{\isasymin}\isaconst{rim{\isacharunderscore}{\kern0pt}fvT}\ \isavar{X}{\isachardot}{\kern0pt}\ \isavar{{\isasymtau}}\ \isabound{j}\ {\isacharequal}{\kern0pt}\ \isavar{{\isasymtau}{\isacharprime}{\kern0pt}}\ \isabound{j}\ {\isasymLongrightarrow}\ \isaconst{rim{\isacharunderscore}{\kern0pt}hyp}\ \isavar{imp}\ \isavar{X}\ \isavar{{\isasymtau}}\ \isavar{{\isasymrho}}\ \isavar{x}\ \isavar{x{\isacharprime}{\kern0pt}}\ \isavar{w}\ {\isacharequal}{\kern0pt}\ \isaconst{rim{\isacharunderscore}{\kern0pt}hyp}\ \isavar{imp}\ \isavar{X}\ \isavar{{\isasymtau}{\isacharprime}{\kern0pt}}\ \isavar{{\isasymrho}}\ \isavar{x}\ \isavar{x{\isacharprime}{\kern0pt}}\ \isavar{w}}%
}%
\SNIP{Hybrids-Paper-Statements:thm:rim-hyp-ren+1-0}{%
\isakeywordONE{thm}\isamarkupfalse%
\ rim{\isacharunderscore}{\kern0pt}hyp{\isacharunderscore}{\kern0pt}ren%
\isanewline%
}%
\SNIP{Hybrids-Paper-Statements:thm:rim-hyp-ren+1-1}{%
\isa{{\isasymlbrakk}\isaconst{strict{\isacharunderscore}{\kern0pt}mono{\isacharunderscore}{\kern0pt}on}\ \isactrlbold {\isasymnat}\ \isavar{s}{\isacharsemicolon}{\kern0pt}\ {\isasymAnd}\isabound{i}{\isachardot}{\kern0pt}\ \isaconst{rga{\isachardot}{\kern0pt}cmLk}\ \isavar{{\isasymrho}{\isacharprime}{\kern0pt}}\ {\isacharparenleft}{\kern0pt}\isavar{s}\ \isabound{i}{\isacharparenright}{\kern0pt}\ {\isacharequal}{\kern0pt}\ \isaconst{rga{\isachardot}{\kern0pt}cmLk}\ \isavar{{\isasymrho}}\ \isabound{i}{\isasymrbrakk}\ {\isasymLongrightarrow}\ \isaconst{rim{\isacharunderscore}{\kern0pt}hyp}\ \isavar{imp}\ \isavar{X}\ {\isacharparenleft}{\kern0pt}{\isasymlambda}\isabound{j}{\isachardot}{\kern0pt}\ \isaconst{gms{\isacharunderscore}{\kern0pt}renO}\ \isavar{s}\ {\isacharparenleft}{\kern0pt}\isavar{{\isasymtau}}\ \isabound{j}{\isacharparenright}{\kern0pt}{\isacharparenright}{\kern0pt}\ \isavar{{\isasymrho}{\isacharprime}{\kern0pt}}\ \isavar{x}\ \isavar{x{\isacharprime}{\kern0pt}}\ \isavar{w}\ {\isacharequal}{\kern0pt}\ \isaconst{rim{\isacharunderscore}{\kern0pt}hyp}\ \isavar{imp}\ \isavar{X}\ \isavar{{\isasymtau}}\ \isavar{{\isasymrho}}\ \isavar{x}\ \isavar{x{\isacharprime}{\kern0pt}}\ \isavar{w}}%
}%
\SNIP{Hybrids-Paper-Statements:thm:rim-hyp-sub+1-0}{%
\isakeywordONE{thm}\isamarkupfalse%
\ rim{\isacharunderscore}{\kern0pt}hyp{\isacharunderscore}{\kern0pt}sub%
\isanewline%
}%
\SNIP{Hybrids-Paper-Statements:thm:rim-hyp-sub+1-1}{%
\isa{\isaconst{rim{\isacharunderscore}{\kern0pt}hyp}\ \isavar{imp}\ {\isacharparenleft}{\kern0pt}\isaconst{gms{\isacharunderscore}{\kern0pt}subT}\ \isavar{{\isasymsigma}}\ \isavar{A}{\isacharparenright}{\kern0pt}\ \isavar{{\isasymtau}}\ \isavar{{\isasymrho}}\ \isavar{x}\ \isavar{x{\isacharprime}{\kern0pt}}\ \isavar{w}\ {\isacharequal}{\kern0pt}\ \isaconst{rim{\isacharunderscore}{\kern0pt}hyp}\ \isavar{imp}\ \isavar{A}\ {\isacharparenleft}{\kern0pt}\isaconst{gtm{\isacharunderscore}{\kern0pt}cmp}\ \isavar{{\isasymtau}}\ \isavar{{\isasymsigma}}{\isacharparenright}{\kern0pt}\ \isavar{{\isasymrho}}\ \isavar{x}\ \isavar{x{\isacharprime}{\kern0pt}}\ \isavar{w}}%
}%
\SNIP{Hybrids-Paper-Statements:thm:rim-per-R+1-0}{%
\isakeywordONE{thm}\isamarkupfalse%
\ rim{\isacharunderscore}{\kern0pt}per{\isacharunderscore}{\kern0pt}R%
\isanewline%
}%
\SNIP{Hybrids-Paper-Statements:thm:rim-per-R+1-1}{%
\isa{\isaconst{rim{\isacharunderscore}{\kern0pt}per}\ \isaconst{rim{\isacharunderscore}{\kern0pt}impR}\ \isavar{X}\ \isavar{{\isasymtau}}\ \isavar{{\isasymrho}}\ \isavar{z}\ \isavar{z{\isacharprime}{\kern0pt}}\ {\isacharequal}{\kern0pt}\ \isaconst{gmk{\isacharunderscore}{\kern0pt}per}\ \isavar{X}\ \isavar{{\isasymtau}}\ \isavar{{\isasymrho}}\ \isavar{z}\ \isavar{z{\isacharprime}{\kern0pt}}}%
}%
\SNIP{Hybrids-Paper-Statements:thm:rim-per-agree+1-0}{%
\isakeywordONE{thm}\isamarkupfalse%
\ rim{\isacharunderscore}{\kern0pt}per{\isacharunderscore}{\kern0pt}agree%
\isanewline%
}%
\SNIP{Hybrids-Paper-Statements:thm:rim-per-agree+1-1}{%
\isa{{\isasymforall}\isabound{j}{\isasymin}\isaconst{rim{\isacharunderscore}{\kern0pt}fvT}\ \isavar{X}{\isachardot}{\kern0pt}\ \isavar{{\isasymtau}}\ \isabound{j}\ {\isacharequal}{\kern0pt}\ \isavar{{\isasymtau}{\isacharprime}{\kern0pt}}\ \isabound{j}\ {\isasymLongrightarrow}\ \isaconst{rim{\isacharunderscore}{\kern0pt}per}\ \isavar{imp}\ \isavar{X}\ \isavar{{\isasymtau}}\ \isavar{{\isasymrho}}\ \isavar{z}\ \isavar{z{\isacharprime}{\kern0pt}}\ {\isacharequal}{\kern0pt}\ \isaconst{rim{\isacharunderscore}{\kern0pt}per}\ \isavar{imp}\ \isavar{X}\ \isavar{{\isasymtau}{\isacharprime}{\kern0pt}}\ \isavar{{\isasymrho}}\ \isavar{z}\ \isavar{z{\isacharprime}{\kern0pt}}}%
}%
\SNIP{Hybrids-Paper-Statements:thm:rim-per-bsub+1-0}{%
\isakeywordONE{thm}\isamarkupfalse%
\ rim{\isacharunderscore}{\kern0pt}per{\isacharunderscore}{\kern0pt}bsub%
\isanewline%
}%
\SNIP{Hybrids-Paper-Statements:thm:rim-per-bsub+1-1}{%
\isa{\isaconst{rim{\isacharunderscore}{\kern0pt}impS}\ \isavar{imp}\ {\isasymLongrightarrow}\ \isaconst{bsub}\ \isavar{a}\ {\isacharparenleft}{\kern0pt}\isaconst{rim{\isacharunderscore}{\kern0pt}per}\ \isavar{imp}\ \isavar{X}\ \isavar{{\isasymtau}}\ \isavar{{\isasymrho}}\ \isavar{z}\ \isavar{z{\isacharprime}{\kern0pt}}{\isacharparenright}{\kern0pt}\ {\isacharequal}{\kern0pt}\ \isaconst{rim{\isacharunderscore}{\kern0pt}per}\ \isavar{imp}\ \isavar{X}\ \isavar{{\isasymtau}}\ {\isacharparenleft}{\kern0pt}\isaconst{map}\ {\isacharparenleft}{\kern0pt}\isaconst{bsub}\ \isavar{a}{\isacharparenright}{\kern0pt}\ \isavar{{\isasymrho}}{\isacharparenright}{\kern0pt}\ {\isacharparenleft}{\kern0pt}\isaconst{bsub}\ \isavar{a}\ \isavar{z}{\isacharparenright}{\kern0pt}\ {\isacharparenleft}{\kern0pt}\isaconst{bsub}\ \isavar{a}\ \isavar{z{\isacharprime}{\kern0pt}}{\isacharparenright}{\kern0pt}}%
}%
\SNIP{Hybrids-Paper-Statements:thm:rim-per-lift+1-0}{%
\isakeywordONE{thm}\isamarkupfalse%
\ rim{\isacharunderscore}{\kern0pt}per{\isacharunderscore}{\kern0pt}lift%
\isanewline%
}%
\SNIP{Hybrids-Paper-Statements:thm:rim-per-lift+1-1}{%
\isa{\isaconst{rim{\isacharunderscore}{\kern0pt}impS}\ \isavar{imp}\ {\isasymLongrightarrow}\ \isaconst{lift}\ \isavar{k}\ \isavar{n}\ {\isacharparenleft}{\kern0pt}\isaconst{rim{\isacharunderscore}{\kern0pt}per}\ \isavar{imp}\ \isavar{X}\ \isavar{{\isasymtau}}\ \isavar{{\isasymrho}}\ \isavar{z}\ \isavar{z{\isacharprime}{\kern0pt}}{\isacharparenright}{\kern0pt}\ {\isacharequal}{\kern0pt}\ \isaconst{rim{\isacharunderscore}{\kern0pt}per}\ \isavar{imp}\ \isavar{X}\ \isavar{{\isasymtau}}\ {\isacharparenleft}{\kern0pt}\isaconst{map}\ {\isacharparenleft}{\kern0pt}\isaconst{lift}\ \isavar{k}\ \isavar{n}{\isacharparenright}{\kern0pt}\ \isavar{{\isasymrho}}{\isacharparenright}{\kern0pt}\ {\isacharparenleft}{\kern0pt}\isaconst{lift}\ \isavar{k}\ \isavar{n}\ \isavar{z}{\isacharparenright}{\kern0pt}\ {\isacharparenleft}{\kern0pt}\isaconst{lift}\ \isavar{k}\ \isavar{n}\ \isavar{z{\isacharprime}{\kern0pt}}{\isacharparenright}{\kern0pt}}%
}%
\SNIP{Hybrids-Paper-Statements:thm:rim-per-ren+1-0}{%
\isakeywordONE{thm}\isamarkupfalse%
\ rim{\isacharunderscore}{\kern0pt}per{\isacharunderscore}{\kern0pt}ren%
\isanewline%
}%
\SNIP{Hybrids-Paper-Statements:thm:rim-per-ren+1-1}{%
\isa{{\isasymlbrakk}\isaconst{strict{\isacharunderscore}{\kern0pt}mono{\isacharunderscore}{\kern0pt}on}\ \isactrlbold {\isasymnat}\ \isavar{s}{\isacharsemicolon}{\kern0pt}\ {\isasymAnd}\isabound{i}{\isachardot}{\kern0pt}\ \isaconst{rga{\isachardot}{\kern0pt}cmLk}\ \isavar{{\isasymrho}{\isacharprime}{\kern0pt}}\ {\isacharparenleft}{\kern0pt}\isavar{s}\ \isabound{i}{\isacharparenright}{\kern0pt}\ {\isacharequal}{\kern0pt}\ \isaconst{rga{\isachardot}{\kern0pt}cmLk}\ \isavar{{\isasymrho}}\ \isabound{i}{\isasymrbrakk}\ {\isasymLongrightarrow}\ \isaconst{rim{\isacharunderscore}{\kern0pt}per}\ \isavar{imp}\ \isavar{X}\ {\isacharparenleft}{\kern0pt}{\isasymlambda}\isabound{j}{\isachardot}{\kern0pt}\ \isaconst{gms{\isacharunderscore}{\kern0pt}renO}\ \isavar{s}\ {\isacharparenleft}{\kern0pt}\isavar{{\isasymtau}}\ \isabound{j}{\isacharparenright}{\kern0pt}{\isacharparenright}{\kern0pt}\ \isavar{{\isasymrho}{\isacharprime}{\kern0pt}}\ \isavar{z}\ \isavar{z{\isacharprime}{\kern0pt}}\ {\isacharequal}{\kern0pt}\ \isaconst{rim{\isacharunderscore}{\kern0pt}per}\ \isavar{imp}\ \isavar{X}\ \isavar{{\isasymtau}}\ \isavar{{\isasymrho}}\ \isavar{z}\ \isavar{z{\isacharprime}{\kern0pt}}}%
}%
\SNIP{Hybrids-Paper-Statements:thm:rim-per-sub+1-0}{%
\isakeywordONE{thm}\isamarkupfalse%
\ rim{\isacharunderscore}{\kern0pt}per{\isacharunderscore}{\kern0pt}sub%
\isanewline%
}%
\SNIP{Hybrids-Paper-Statements:thm:rim-per-sub+1-1}{%
\isa{\isaconst{rim{\isacharunderscore}{\kern0pt}per}\ \isavar{imp}\ {\isacharparenleft}{\kern0pt}\isaconst{gms{\isacharunderscore}{\kern0pt}subT}\ \isavar{{\isasymsigma}}\ \isavar{A}{\isacharparenright}{\kern0pt}\ \isavar{{\isasymtau}}\ \isavar{{\isasymrho}}\ \isavar{z}\ \isavar{z{\isacharprime}{\kern0pt}}\ {\isacharequal}{\kern0pt}\ \isaconst{rim{\isacharunderscore}{\kern0pt}per}\ \isavar{imp}\ \isavar{A}\ {\isacharparenleft}{\kern0pt}\isaconst{gtm{\isacharunderscore}{\kern0pt}cmp}\ \isavar{{\isasymtau}}\ \isavar{{\isasymsigma}}{\isacharparenright}{\kern0pt}\ \isavar{{\isasymrho}}\ \isavar{z}\ \isavar{z{\isacharprime}{\kern0pt}}}%
}%
\SNIP{Hybrids-Paper-Statements:thm:rim-per-sub1+1-0}{%
\isakeywordONE{thm}\isamarkupfalse%
\ rim{\isacharunderscore}{\kern0pt}per{\isacharunderscore}{\kern0pt}sub{\isadigit{1}}%
\isanewline%
}%
\SNIP{Hybrids-Paper-Statements:thm:rim-per-sub1+1-1}{%
\isa{\isaconst{rim{\isacharunderscore}{\kern0pt}impS}\ \isavar{imp}\ {\isasymLongrightarrow}\ {\isacharbrackleft}{\kern0pt}\isavar{i}{\isasymZpinj}\isavar{s}{\isacharbrackright}{\kern0pt}\isaconst{rim{\isacharunderscore}{\kern0pt}per}\ \isavar{imp}\ \isavar{X}\ \isavar{{\isasymtau}}\ \isavar{{\isasymrho}}\ \isavar{z}\ \isavar{z{\isacharprime}{\kern0pt}}\ {\isacharequal}{\kern0pt}\ \isaconst{rim{\isacharunderscore}{\kern0pt}per}\ \isavar{imp}\ \isavar{X}\ \isavar{{\isasymtau}}\ {\isacharparenleft}{\kern0pt}\isaconst{map}\ {\isacharparenleft}{\kern0pt}\isaconst{sub{\isadigit{1}}}\ \isavar{i}\ \isavar{s}{\isacharparenright}{\kern0pt}\ \isavar{{\isasymrho}}{\isacharparenright}{\kern0pt}\ {\isacharparenleft}{\kern0pt}{\isacharbrackleft}{\kern0pt}\isavar{i}{\isasymZpinj}\isavar{s}{\isacharbrackright}{\kern0pt}\isavar{z}{\isacharparenright}{\kern0pt}\ {\isacharparenleft}{\kern0pt}{\isacharbrackleft}{\kern0pt}\isavar{i}{\isasymZpinj}\isavar{s}{\isacharbrackright}{\kern0pt}\isavar{z{\isacharprime}{\kern0pt}}{\isacharparenright}{\kern0pt}}%
}%
\SNIP{Hybrids-Paper-Statements:thm:rim-per-subf+1-0}{%
\isakeywordONE{thm}\isamarkupfalse%
\ rim{\isacharunderscore}{\kern0pt}per{\isacharunderscore}{\kern0pt}subf%
\isanewline%
}%
\SNIP{Hybrids-Paper-Statements:thm:rim-per-subf+1-1}{%
\isa{\isaconst{rim{\isacharunderscore}{\kern0pt}impS}\ \isavar{imp}\ {\isasymLongrightarrow}\ \isavar{g}\ {\isasymdownharpoonleft}\ \isaconst{rim{\isacharunderscore}{\kern0pt}per}\ \isavar{imp}\ \isavar{X}\ \isavar{{\isasymtau}}\ \isavar{{\isasymrho}}\ \isavar{z}\ \isavar{z{\isacharprime}{\kern0pt}}\ {\isacharequal}{\kern0pt}\ \isaconst{rim{\isacharunderscore}{\kern0pt}per}\ \isavar{imp}\ \isavar{X}\ \isavar{{\isasymtau}}\ {\isacharparenleft}{\kern0pt}\isaconst{map}\ {\isacharparenleft}{\kern0pt}{\isacharparenleft}{\kern0pt}{\isasymdownharpoonleft}{\isacharparenright}{\kern0pt}\ \isavar{g}{\isacharparenright}{\kern0pt}\ \isavar{{\isasymrho}}{\isacharparenright}{\kern0pt}\ {\isacharparenleft}{\kern0pt}\isavar{g}\ {\isasymdownharpoonleft}\ \isavar{z}{\isacharparenright}{\kern0pt}\ {\isacharparenleft}{\kern0pt}\isavar{g}\ {\isasymdownharpoonleft}\ \isavar{z{\isacharprime}{\kern0pt}}{\isacharparenright}{\kern0pt}}%
}%
\SNIP{Hybrids-Paper-Statements:thm:rim-pi-bsub1+1-0}{%
\isakeywordONE{thm}\isamarkupfalse%
\ rim{\isacharunderscore}{\kern0pt}pi{\isacharunderscore}{\kern0pt}bsub{\isadigit{1}}%
\isanewline%
}%
\SNIP{Hybrids-Paper-Statements:thm:rim-pi-bsub1+1-1}{%
\isa{\isaconst{rim{\isacharunderscore}{\kern0pt}impS}\ \isavar{imp}\ {\isasymLongrightarrow}\ \isaconst{bsub}\ \isavar{x}\ {\isacharparenleft}{\kern0pt}\isaconst{allq}\ {\isacharparenleft}{\kern0pt}\isaconst{allq}\ {\isacharparenleft}{\kern0pt}\isaconst{rim{\isacharunderscore}{\kern0pt}piB}\ \isavar{imp}\ \isavar{A}\ \isavar{B}\ \isavar{{\isasymtau}}\ {\isacharparenleft}{\kern0pt}\isaconst{map}\ {\isacharparenleft}{\kern0pt}\isaconst{lift}\ {\isadigit{0}}\ {\isadigit{3}}{\isacharparenright}{\kern0pt}\ \isavar{{\isasymrho}}{\isacharparenright}{\kern0pt}\ {\isacharparenleft}{\kern0pt}\isaconst{lift}\ {\isadigit{0}}\ {\isadigit{3}}\ \isavar{z}{\isacharparenright}{\kern0pt}\ {\isacharparenleft}{\kern0pt}\isaconst{lift}\ {\isadigit{0}}\ {\isadigit{3}}\ \isavar{z{\isacharprime}{\kern0pt}}{\isacharparenright}{\kern0pt}\ {\isacharparenleft}{\kern0pt}\isaconst{trmVar}\ {\isadigit{2}}{\isacharparenright}{\kern0pt}\ {\isacharparenleft}{\kern0pt}\isaconst{trmVar}\ {\isadigit{1}}{\isacharparenright}{\kern0pt}\ \isactrlbold v\isactrlsub {\isadigit{0}}{\isacharparenright}{\kern0pt}{\isacharparenright}{\kern0pt}{\isacharparenright}{\kern0pt}\ {\isacharequal}{\kern0pt}\ \isaconst{allq}\ {\isacharparenleft}{\kern0pt}\isaconst{allq}\ {\isacharparenleft}{\kern0pt}\isaconst{rim{\isacharunderscore}{\kern0pt}piB}\ \isavar{imp}\ \isavar{A}\ \isavar{B}\ \isavar{{\isasymtau}}\ {\isacharparenleft}{\kern0pt}\isaconst{map}\ {\isacharparenleft}{\kern0pt}\isaconst{lift}\ {\isadigit{0}}\ {\isadigit{2}}{\isacharparenright}{\kern0pt}\ \isavar{{\isasymrho}}{\isacharparenright}{\kern0pt}\ {\isacharparenleft}{\kern0pt}\isaconst{lift}\ {\isadigit{0}}\ {\isadigit{2}}\ \isavar{z}{\isacharparenright}{\kern0pt}\ {\isacharparenleft}{\kern0pt}\isaconst{lift}\ {\isadigit{0}}\ {\isadigit{2}}\ \isavar{z{\isacharprime}{\kern0pt}}{\isacharparenright}{\kern0pt}\ {\isacharparenleft}{\kern0pt}\isaconst{lift}\ {\isadigit{0}}\ {\isadigit{2}}\ \isavar{x}{\isacharparenright}{\kern0pt}\ {\isacharparenleft}{\kern0pt}\isaconst{trmVar}\ {\isadigit{1}}{\isacharparenright}{\kern0pt}\ \isactrlbold v\isactrlsub {\isadigit{0}}{\isacharparenright}{\kern0pt}{\isacharparenright}{\kern0pt}}%
}%
\SNIP{Hybrids-Paper-Statements:thm:rim-pi-bsub3+1-0}{%
\isakeywordONE{thm}\isamarkupfalse%
\ rim{\isacharunderscore}{\kern0pt}pi{\isacharunderscore}{\kern0pt}bsub{\isadigit{3}}%
\isanewline%
}%
\SNIP{Hybrids-Paper-Statements:thm:rim-pi-bsub3+1-1}{%
\isa{\isaconst{rim{\isacharunderscore}{\kern0pt}impS}\ \isavar{imp}\ {\isasymLongrightarrow}\ \isaconst{bsub}\ \isavar{w}\ {\isacharparenleft}{\kern0pt}\isaconst{rim{\isacharunderscore}{\kern0pt}piB}\ \isavar{imp}\ \isavar{A}\ \isavar{B}\ \isavar{{\isasymtau}}\ {\isacharparenleft}{\kern0pt}\isaconst{map}\ \isaconst{lift{\isacharunderscore}{\kern0pt}{\isadigit{0}}{\isacharunderscore}{\kern0pt}{\isadigit{1}}}\ \isavar{{\isasymrho}}{\isacharparenright}{\kern0pt}\ {\isacharparenleft}{\kern0pt}{\isasymupharpoonleft}\isavar{z}{\isacharparenright}{\kern0pt}\ {\isacharparenleft}{\kern0pt}{\isasymupharpoonleft}\isavar{z{\isacharprime}{\kern0pt}}{\isacharparenright}{\kern0pt}\ {\isacharparenleft}{\kern0pt}{\isasymupharpoonleft}\isavar{x}{\isacharparenright}{\kern0pt}\ {\isacharparenleft}{\kern0pt}{\isasymupharpoonleft}\isavar{x{\isacharprime}{\kern0pt}}{\isacharparenright}{\kern0pt}\ \isactrlbold v\isactrlsub {\isadigit{0}}{\isacharparenright}{\kern0pt}\ {\isacharequal}{\kern0pt}\ \isaconst{rim{\isacharunderscore}{\kern0pt}piB}\ \isavar{imp}\ \isavar{A}\ \isavar{B}\ \isavar{{\isasymtau}}\ \isavar{{\isasymrho}}\ \isavar{z}\ \isavar{z{\isacharprime}{\kern0pt}}\ \isavar{x}\ \isavar{x{\isacharprime}{\kern0pt}}\ \isavar{w}}%
}%
\SNIP{Hybrids-Paper-Statements:thm:sat-gzf-kur-fo+1-0}{%
\isakeywordONE{thm}\isamarkupfalse%
\ sat{\isacharunderscore}{\kern0pt}gzf{\isacharunderscore}{\kern0pt}kur{\isacharunderscore}{\kern0pt}fo%
\isanewline%
}%
\SNIP{Hybrids-Paper-Statements:thm:sat-gzf-kur-fo+1-1}{%
\isa{\isaconst{kur{\isacharunderscore}{\kern0pt}fo}\ \isaconst{gzS}\ \isaconst{gzEq}\ \isaconst{gzMem}\ \isaconst{gzAll}\ {\isacharparenleft}{\kern0pt}\isaconst{wftx}\ \isaconst{gzE}{\isacharparenright}{\kern0pt}\ {\isacharparenleft}{\kern0pt}\isaconst{hstepx}\ \isaconst{gzE}{\isacharparenright}{\kern0pt}\ {\isacharparenleft}{\kern0pt}\isaconst{gzf{\isacharunderscore}{\kern0pt}ent}\ \isavar{gp}{\isacharparenright}{\kern0pt}\ \isaconst{gzPair}\ \isaconst{gzUni}\ \isaconst{gzSep}\ \isaconst{gzEmp}\ \isaconst{gzRep}}%
}%
\SNIP{Hybrids-Paper-Statements:thm:sat-gzf-kur-fo-nind+1-0}{%
\isakeywordONE{thm}\isamarkupfalse%
\ sat{\isacharunderscore}{\kern0pt}gzf{\isacharunderscore}{\kern0pt}kur{\isacharunderscore}{\kern0pt}fo{\isacharunderscore}{\kern0pt}nind%
\isanewline%
}%
\SNIP{Hybrids-Paper-Statements:thm:sat-gzf-kur-fo-nind+1-1}{%
\isa{{\isasymlbrakk}\isaconst{PNind}\ {\isasymin}\ \isavar{gp}{\isacharsemicolon}{\kern0pt}\ \isaconst{PSati}\ {\isasymin}\ \isavar{gp}{\isasymrbrakk}\ {\isasymLongrightarrow}\ \isaconst{kur{\isacharunderscore}{\kern0pt}fo{\isacharunderscore}{\kern0pt}nind}\ \isaconst{gzS}\ \isaconst{gzEq}\ \isaconst{gzMem}\ \isaconst{gzAll}\ {\isacharparenleft}{\kern0pt}\isaconst{wftx}\ \isaconst{gzE}{\isacharparenright}{\kern0pt}\ {\isacharparenleft}{\kern0pt}\isaconst{hstepx}\ \isaconst{gzE}{\isacharparenright}{\kern0pt}\ {\isacharparenleft}{\kern0pt}\isaconst{gzf{\isacharunderscore}{\kern0pt}ent}\ \isavar{gp}{\isacharparenright}{\kern0pt}\ \isaconst{gzPair}\ \isaconst{gzUni}\ \isaconst{gzSep}\ \isaconst{gzEmp}\ \isaconst{gzRep}}%
}%
\SNIP{Hybrids-Paper-Statements:thm:tc-SC-embed+1-0}{%
\isakeywordONE{thm}\isamarkupfalse%
\ tc{\isacharunderscore}{\kern0pt}SC{\isacharunderscore}{\kern0pt}embed%
\isanewline%
}%
\SNIP{Hybrids-Paper-Statements:thm:tc-SC-embed+1-1}{%
\isa{{\isasymlbrakk}\isaconst{PSati}\ {\isasymin}\ \isavar{gp}{\isacharsemicolon}{\kern0pt}\ \isaconst{PInf}\ {\isasymin}\ \isavar{gp}{\isacharsemicolon}{\kern0pt}\ \isaconst{PFound}\ {\isasymin}\ \isavar{gp}{\isacharsemicolon}{\kern0pt}\ \isaconst{prf{\isacharunderscore}{\kern0pt}derives{\isachardot}{\kern0pt}valid}\ {\isacharparenleft}{\kern0pt}\isaconst{gx{\isacharunderscore}{\kern0pt}zder}\ {\isacharparenleft}{\kern0pt}{\isasymlambda}{\isacharunderscore}{\kern0pt}{\isachardot}{\kern0pt}\ \isaconst{True}{\isacharparenright}{\kern0pt}\ {\isacharparenleft}{\kern0pt}{\isasymlambda}\isabound{c}{\isachardot}{\kern0pt}\ \isaconst{zf{\isacharunderscore}{\kern0pt}syntax{\isachardot}{\kern0pt}zf{\isacharunderscore}{\kern0pt}axiom}\ {\isasymlbrace}\isaconst{roNot}{\isasymrbrace}\ {\isasymlbrace}\isaconst{roOr}{\isasymrbrace}\ {\isasymlbrace}\isaconst{roEq}{\isasymrbrace}\ {\isadigit{1}}{\isadigit{0}}\ {\isadigit{1}}{\isadigit{1}}\ \isavar{wac}\ \isabound{c}\ {\isasymor}\ \isaconst{tcAx}\ \isabound{c}{\isacharparenright}{\kern0pt}{\isacharparenright}{\kern0pt}\ \isavar{P}{\isacharsemicolon}{\kern0pt}\ \isaconst{zf{\isacharunderscore}{\kern0pt}syntax{\isachardot}{\kern0pt}zz{\isacharunderscore}{\kern0pt}xwf{\isacharunderscore}{\kern0pt}prf}\ {\isasymlbrace}\isaconst{roNot}{\isasymrbrace}\ {\isasymlbrace}\isaconst{roOr}{\isasymrbrace}\ {\isasymlbrace}\isaconst{roEq}{\isasymrbrace}\ {\isadigit{1}}{\isadigit{0}}\ {\isadigit{1}}{\isadigit{1}}\ {\isacharbraceleft}{\kern0pt}{\isadigit{2}}{\isadigit{4}}{\isacharbraceright}{\kern0pt}\ {\isacharparenleft}{\kern0pt}{\isasymlambda}{\isacharunderscore}{\kern0pt}{\isachardot}{\kern0pt}\ {\isadigit{2}}{\isacharparenright}{\kern0pt}\ \isavar{P}{\isacharsemicolon}{\kern0pt}\ \isavar{P}\ {\isasymC}{\isasymlbrakk}\isavar{{\isasymGamma}}\ {\isasymturnstile}\ \isavar{c}{\isasymrbrakk}{\isacharsemicolon}{\kern0pt}\ {\isasymAnd}\isabound{i}{\isachardot}{\kern0pt}\ \isaconst{free}\ \isabound{i}\ \isavar{{\isasymGamma}}\ {\isasymLongrightarrow}\ \isabound{i}\ {\isacharbar}{\kern0pt}{\isasymin}{\isacharbar}{\kern0pt}\ \isavar{X}{\isacharsemicolon}{\kern0pt}\ {\isasymAnd}\isabound{i}{\isachardot}{\kern0pt}\ \isaconst{free}\ \isabound{i}\ \isavar{c}\ {\isasymLongrightarrow}\ \isabound{i}\ {\isacharbar}{\kern0pt}{\isasymin}{\isacharbar}{\kern0pt}\ \isavar{X}{\isasymrbrakk}\ {\isasymLongrightarrow}\ \isaconst{gzf{\isacharunderscore}{\kern0pt}ent}\ \isavar{gp}\ {\isacharparenleft}{\kern0pt}\isaconst{gset{\isacharunderscore}{\kern0pt}sigW{\isachardot}{\kern0pt}gzTh}\ \isaconst{gzS}\ \isavar{X}\ {\isacharbar}{\kern0pt}{\isasymunion}{\isacharbar}{\kern0pt}\ \isaconst{gset{\isacharunderscore}{\kern0pt}ops{\isachardot}{\kern0pt}gx{\isacharunderscore}{\kern0pt}tr}\ \isaconst{gzEq}\ \isaconst{gzMem}\ \isaconst{gzAll}\ {\isacharbraceleft}{\kern0pt}{\isadigit{2}}{\isadigit{4}}{\isacharbraceright}{\kern0pt}\ {\isacharparenleft}{\kern0pt}{\isasymlambda}{\isacharunderscore}{\kern0pt}{\isachardot}{\kern0pt}\ {\isadigit{2}}{\isacharparenright}{\kern0pt}\ {\isacharparenleft}{\kern0pt}{\isasymlambda}\isabound{op}\ \isabound{ts}{\isachardot}{\kern0pt}\ \isaconst{tc{\isacharunderscore}{\kern0pt}base{\isachardot}{\kern0pt}tcSat}\ \isaconst{gzEq}\ \isaconst{gzMem}\ \isaconst{gzAll}\ \isaconst{gzPair}\ \isaconst{gzUni}\ \isaconst{gzSep}\ \isaconst{gzEmp}\ {\isacharparenleft}{\kern0pt}\isabound{ts}\ {\isacharbang}{\kern0pt}\ {\isadigit{0}}{\isacharparenright}{\kern0pt}\ {\isacharparenleft}{\kern0pt}\isabound{ts}\ {\isacharbang}{\kern0pt}\ {\isadigit{1}}{\isacharparenright}{\kern0pt}{\isacharparenright}{\kern0pt}\ {\isacharbar}{\kern0pt}{\isacharbackquote}{\kern0pt}{\isacharbar}{\kern0pt}\ \isavar{{\isasymGamma}}{\isacharparenright}{\kern0pt}\ {\isacharparenleft}{\kern0pt}\isaconst{gset{\isacharunderscore}{\kern0pt}ops{\isachardot}{\kern0pt}gx{\isacharunderscore}{\kern0pt}tr}\ \isaconst{gzEq}\ \isaconst{gzMem}\ \isaconst{gzAll}\ {\isacharbraceleft}{\kern0pt}{\isadigit{2}}{\isadigit{4}}{\isacharbraceright}{\kern0pt}\ {\isacharparenleft}{\kern0pt}{\isasymlambda}{\isacharunderscore}{\kern0pt}{\isachardot}{\kern0pt}\ {\isadigit{2}}{\isacharparenright}{\kern0pt}\ {\isacharparenleft}{\kern0pt}{\isasymlambda}\isabound{op}\ \isabound{ts}{\isachardot}{\kern0pt}\ \isaconst{tc{\isacharunderscore}{\kern0pt}base{\isachardot}{\kern0pt}tcSat}\ \isaconst{gzEq}\ \isaconst{gzMem}\ \isaconst{gzAll}\ \isaconst{gzPair}\ \isaconst{gzUni}\ \isaconst{gzSep}\ \isaconst{gzEmp}\ {\isacharparenleft}{\kern0pt}\isabound{ts}\ {\isacharbang}{\kern0pt}\ {\isadigit{0}}{\isacharparenright}{\kern0pt}\ {\isacharparenleft}{\kern0pt}\isabound{ts}\ {\isacharbang}{\kern0pt}\ {\isadigit{1}}{\isacharparenright}{\kern0pt}{\isacharparenright}{\kern0pt}\ \isavar{c}{\isacharparenright}{\kern0pt}}%
}%
\SNIP{Hybrids-Paper-Statements:thm:tu-truth-embed+1-0}{%
\isakeywordONE{thm}\isamarkupfalse%
\ tu{\isacharunderscore}{\kern0pt}truth{\isacharunderscore}{\kern0pt}embed%
\isanewline%
}%
\SNIP{Hybrids-Paper-Statements:thm:tu-truth-embed+1-1}{%
\isa{{\isasymlbrakk}\isaconst{PSati}\ {\isasymin}\ \isavar{gp}{\isacharsemicolon}{\kern0pt}\ \isaconst{PInf}\ {\isasymin}\ \isavar{gp}{\isacharsemicolon}{\kern0pt}\ \isaconst{PFound}\ {\isasymin}\ \isavar{gp}{\isacharsemicolon}{\kern0pt}\ \isaconst{prf{\isacharunderscore}{\kern0pt}derives{\isachardot}{\kern0pt}valid}\ {\isacharparenleft}{\kern0pt}\isaconst{gx{\isacharunderscore}{\kern0pt}zder}\ {\isacharparenleft}{\kern0pt}{\isasymlambda}{\isacharunderscore}{\kern0pt}{\isachardot}{\kern0pt}\ \isaconst{True}{\isacharparenright}{\kern0pt}\ {\isacharparenleft}{\kern0pt}{\isasymlambda}\isabound{c}{\isachardot}{\kern0pt}\ \isaconst{zf{\isacharunderscore}{\kern0pt}syntax{\isachardot}{\kern0pt}zf{\isacharunderscore}{\kern0pt}axiom}\ {\isasymlbrace}\isaconst{roNot}{\isasymrbrace}\ {\isasymlbrace}\isaconst{roOr}{\isasymrbrace}\ {\isasymlbrace}\isaconst{roEq}{\isasymrbrace}\ {\isadigit{1}}{\isadigit{0}}\ {\isadigit{1}}{\isadigit{1}}\ \isavar{wac}\ \isabound{c}\ {\isasymor}\ \isaconst{tuAx}\ \isabound{c}{\isacharparenright}{\kern0pt}{\isacharparenright}{\kern0pt}\ \isavar{P}{\isacharsemicolon}{\kern0pt}\ \isaconst{zf{\isacharunderscore}{\kern0pt}syntax{\isachardot}{\kern0pt}zz{\isacharunderscore}{\kern0pt}xwf{\isacharunderscore}{\kern0pt}prf}\ {\isasymlbrace}\isaconst{roNot}{\isasymrbrace}\ {\isasymlbrace}\isaconst{roOr}{\isasymrbrace}\ {\isasymlbrace}\isaconst{roEq}{\isasymrbrace}\ {\isadigit{1}}{\isadigit{0}}\ {\isadigit{1}}{\isadigit{1}}\ {\isacharbraceleft}{\kern0pt}{\isadigit{2}}{\isadigit{5}}{\isacharbraceright}{\kern0pt}\ {\isacharparenleft}{\kern0pt}{\isasymlambda}{\isacharunderscore}{\kern0pt}{\isachardot}{\kern0pt}\ {\isadigit{1}}{\isacharparenright}{\kern0pt}\ \isavar{P}{\isacharsemicolon}{\kern0pt}\ \isavar{P}\ {\isasymC}{\isasymlbrakk}\isavar{{\isasymGamma}}\ {\isasymturnstile}\ \isavar{c}{\isasymrbrakk}{\isacharsemicolon}{\kern0pt}\ {\isasymAnd}\isabound{i}{\isachardot}{\kern0pt}\ \isaconst{free}\ \isabound{i}\ \isavar{{\isasymGamma}}\ {\isasymLongrightarrow}\ \isabound{i}\ {\isacharbar}{\kern0pt}{\isasymin}{\isacharbar}{\kern0pt}\ \isavar{X}{\isacharsemicolon}{\kern0pt}\ {\isasymAnd}\isabound{i}{\isachardot}{\kern0pt}\ \isaconst{free}\ \isabound{i}\ \isavar{c}\ {\isasymLongrightarrow}\ \isabound{i}\ {\isacharbar}{\kern0pt}{\isasymin}{\isacharbar}{\kern0pt}\ \isavar{X}{\isasymrbrakk}\ {\isasymLongrightarrow}\ \isaconst{gzf{\isacharunderscore}{\kern0pt}ent}\ \isavar{gp}\ {\isacharparenleft}{\kern0pt}\isaconst{gset{\isacharunderscore}{\kern0pt}sigW{\isachardot}{\kern0pt}gzTh}\ \isaconst{gzS}\ \isavar{X}\ {\isacharbar}{\kern0pt}{\isasymunion}{\isacharbar}{\kern0pt}\ \isaconst{gset{\isacharunderscore}{\kern0pt}ops{\isachardot}{\kern0pt}gx{\isacharunderscore}{\kern0pt}tr}\ \isaconst{gzEq}\ \isaconst{gzMem}\ \isaconst{gzAll}\ {\isacharbraceleft}{\kern0pt}{\isadigit{2}}{\isadigit{5}}{\isacharbraceright}{\kern0pt}\ {\isacharparenleft}{\kern0pt}{\isasymlambda}{\isacharunderscore}{\kern0pt}{\isachardot}{\kern0pt}\ {\isadigit{1}}{\isacharparenright}{\kern0pt}\ {\isacharparenleft}{\kern0pt}{\isasymlambda}\isabound{op}\ \isabound{ts}{\isachardot}{\kern0pt}\ \isaconst{tc{\isacharunderscore}{\kern0pt}base{\isachardot}{\kern0pt}tu{\isacharunderscore}{\kern0pt}T}\ \isaconst{gzEq}\ \isaconst{gzMem}\ \isaconst{gzAll}\ \isaconst{gzPair}\ \isaconst{gzUni}\ \isaconst{gzSep}\ \isaconst{gzEmp}\ {\isacharparenleft}{\kern0pt}\isabound{ts}\ {\isacharbang}{\kern0pt}\ {\isadigit{0}}{\isacharparenright}{\kern0pt}{\isacharparenright}{\kern0pt}\ {\isacharbar}{\kern0pt}{\isacharbackquote}{\kern0pt}{\isacharbar}{\kern0pt}\ \isavar{{\isasymGamma}}{\isacharparenright}{\kern0pt}\ {\isacharparenleft}{\kern0pt}\isaconst{gset{\isacharunderscore}{\kern0pt}ops{\isachardot}{\kern0pt}gx{\isacharunderscore}{\kern0pt}tr}\ \isaconst{gzEq}\ \isaconst{gzMem}\ \isaconst{gzAll}\ {\isacharbraceleft}{\kern0pt}{\isadigit{2}}{\isadigit{5}}{\isacharbraceright}{\kern0pt}\ {\isacharparenleft}{\kern0pt}{\isasymlambda}{\isacharunderscore}{\kern0pt}{\isachardot}{\kern0pt}\ {\isadigit{1}}{\isacharparenright}{\kern0pt}\ {\isacharparenleft}{\kern0pt}{\isasymlambda}\isabound{op}\ \isabound{ts}{\isachardot}{\kern0pt}\ \isaconst{tc{\isacharunderscore}{\kern0pt}base{\isachardot}{\kern0pt}tu{\isacharunderscore}{\kern0pt}T}\ \isaconst{gzEq}\ \isaconst{gzMem}\ \isaconst{gzAll}\ \isaconst{gzPair}\ \isaconst{gzUni}\ \isaconst{gzSep}\ \isaconst{gzEmp}\ {\isacharparenleft}{\kern0pt}\isabound{ts}\ {\isacharbang}{\kern0pt}\ {\isadigit{0}}{\isacharparenright}{\kern0pt}{\isacharparenright}{\kern0pt}\ \isavar{c}{\isacharparenright}{\kern0pt}}%
}%
\SNIP{Hybrids-Paper-Statements:thm:zd-allE+1-0}{%
\isakeywordONE{thm}\isamarkupfalse%
\ zd{\isacharunderscore}{\kern0pt}allE%
\isanewline%
}%
\SNIP{Hybrids-Paper-Statements:thm:zd-allE+1-1}{%
\isa{\isavar{P}\ {\isasymC}{\isasymlbrakk}\isavar{{\isasymGamma}}\ {\isasymturnstile}\ \isaconst{trm{\isacharunderscore}{\kern0pt}all{\isacharunderscore}{\kern0pt}prim{\isachardot}{\kern0pt}trmAll}\ {\isadigit{1}}{\isadigit{1}}\ \isavar{b}{\isasymrbrakk}\ {\isasymLongrightarrow}\ \isaconst{gz{\isacharunderscore}{\kern0pt}zder}\ \isavar{Dn}\ \isavar{Ax}\ \isavar{wac}\ \isavar{P}\ \isavar{{\isasymGamma}}\ {\isacharparenleft}{\kern0pt}\isaconst{binst}\ \isavar{a}\ \isavar{b}{\isacharparenright}{\kern0pt}}%
}%
\SNIP{Hybrids-Paper-Statements:thm:zd-allI+1-0}{%
\isakeywordONE{thm}\isamarkupfalse%
\ zd{\isacharunderscore}{\kern0pt}allI%
\isanewline%
}%
\SNIP{Hybrids-Paper-Statements:thm:zd-allI+1-1}{%
\isa{\isavar{P}\ {\isasymC}{\isasymlbrakk}{\isasymupharpoonleft}\isavar{{\isasymGamma}}\ {\isasymturnstile}\ \isavar{b}{\isasymrbrakk}\ {\isasymLongrightarrow}\ \isaconst{gz{\isacharunderscore}{\kern0pt}zder}\ \isavar{Dn}\ \isavar{Ax}\ \isavar{wac}\ \isavar{P}\ \isavar{{\isasymGamma}}\ {\isacharparenleft}{\kern0pt}\isaconst{trm{\isacharunderscore}{\kern0pt}all{\isacharunderscore}{\kern0pt}prim{\isachardot}{\kern0pt}trmAll}\ {\isadigit{1}}{\isadigit{1}}\ \isavar{b}{\isacharparenright}{\kern0pt}}%
}%
\SNIP{Hybrids-Paper-Statements:thm:zd-ax+1-0}{%
\isakeywordONE{thm}\isamarkupfalse%
\ zd{\isacharunderscore}{\kern0pt}ax%
\isanewline%
}%
\SNIP{Hybrids-Paper-Statements:thm:zd-ax+1-1}{%
\isa{{\isasymlbrakk}\isaconst{zf{\isacharunderscore}{\kern0pt}syntax{\isachardot}{\kern0pt}zf{\isacharunderscore}{\kern0pt}axiom}\ {\isasymlbrace}\isaconst{roNot}{\isasymrbrace}\ {\isasymlbrace}\isaconst{roOr}{\isasymrbrace}\ {\isasymlbrace}\isaconst{roEq}{\isasymrbrace}\ {\isadigit{1}}{\isadigit{0}}\ {\isadigit{1}}{\isadigit{1}}\ \isavar{wac}\ \isavar{c}{\isacharsemicolon}{\kern0pt}\ \isavar{Ax}\ \isavar{c}{\isasymrbrakk}\ {\isasymLongrightarrow}\ \isaconst{gz{\isacharunderscore}{\kern0pt}zder}\ \isavar{Dn}\ \isavar{Ax}\ \isavar{wac}\ \isavar{P}\ \isavar{{\isasymGamma}}\ \isavar{c}}%
}%
\SNIP{Hybrids-Paper-Statements:thm:zd-disjE+1-0}{%
\isakeywordONE{thm}\isamarkupfalse%
\ zd{\isacharunderscore}{\kern0pt}disjE%
\isanewline%
}%
\SNIP{Hybrids-Paper-Statements:thm:zd-disjE+1-1}{%
\isa{{\isasymlbrakk}\isavar{P}\ {\isasymC}{\isasymlbrakk}\isavar{{\isasymGamma}}\ {\isasymturnstile}\ \isavar{a}\ \isactrlbold {\isasymor}\ \isavar{b}{\isasymrbrakk}{\isacharsemicolon}{\kern0pt}\ \isavar{P}\ {\isasymC}{\isasymlbrakk}\isavar{a}\ {\isasymtriangleright}\ \isavar{{\isasymGamma}}\ {\isasymturnstile}\ \isavar{c}{\isasymrbrakk}{\isacharsemicolon}{\kern0pt}\ \isavar{P}\ {\isasymC}{\isasymlbrakk}\isavar{b}\ {\isasymtriangleright}\ \isavar{{\isasymGamma}}\ {\isasymturnstile}\ \isavar{c}{\isasymrbrakk}{\isasymrbrakk}\ {\isasymLongrightarrow}\ \isaconst{gz{\isacharunderscore}{\kern0pt}zder}\ \isavar{Dn}\ \isavar{Ax}\ \isavar{wac}\ \isavar{P}\ \isavar{{\isasymGamma}}\ \isavar{c}}%
}%
\SNIP{Hybrids-Paper-Statements:thm:zd-disjI1+1-0}{%
\isakeywordONE{thm}\isamarkupfalse%
\ zd{\isacharunderscore}{\kern0pt}disjI{\isadigit{1}}%
\isanewline%
}%
\SNIP{Hybrids-Paper-Statements:thm:zd-disjI1+1-1}{%
\isa{\isavar{P}\ {\isasymC}{\isasymlbrakk}\isavar{{\isasymGamma}}\ {\isasymturnstile}\ \isavar{a}{\isasymrbrakk}\ {\isasymLongrightarrow}\ \isaconst{gz{\isacharunderscore}{\kern0pt}zder}\ \isavar{Dn}\ \isavar{Ax}\ \isavar{wac}\ \isavar{P}\ \isavar{{\isasymGamma}}\ {\isacharparenleft}{\kern0pt}\isavar{a}\ \isactrlbold {\isasymor}\ \isavar{b}{\isacharparenright}{\kern0pt}}%
}%
\SNIP{Hybrids-Paper-Statements:thm:zd-disjI2+1-0}{%
\isakeywordONE{thm}\isamarkupfalse%
\ zd{\isacharunderscore}{\kern0pt}disjI{\isadigit{2}}%
\isanewline%
}%
\SNIP{Hybrids-Paper-Statements:thm:zd-disjI2+1-1}{%
\isa{\isavar{P}\ {\isasymC}{\isasymlbrakk}\isavar{{\isasymGamma}}\ {\isasymturnstile}\ \isavar{b}{\isasymrbrakk}\ {\isasymLongrightarrow}\ \isaconst{gz{\isacharunderscore}{\kern0pt}zder}\ \isavar{Dn}\ \isavar{Ax}\ \isavar{wac}\ \isavar{P}\ \isavar{{\isasymGamma}}\ {\isacharparenleft}{\kern0pt}\isavar{a}\ \isactrlbold {\isasymor}\ \isavar{b}{\isacharparenright}{\kern0pt}}%
}%
\SNIP{Hybrids-Paper-Statements:thm:zd-dnegE+1-0}{%
\isakeywordONE{thm}\isamarkupfalse%
\ zd{\isacharunderscore}{\kern0pt}dnegE%
\isanewline%
}%
\SNIP{Hybrids-Paper-Statements:thm:zd-dnegE+1-1}{%
\isa{\isavar{P}\ {\isasymC}{\isasymlbrakk}\isavar{{\isasymGamma}}\ {\isasymturnstile}\ \isactrlbold {\isasymnot}\isactrlbold {\isasymnot}\isavar{a}{\isasymrbrakk}\ {\isasymLongrightarrow}\ \isaconst{gz{\isacharunderscore}{\kern0pt}zder}\ \isavar{Dn}\ \isavar{Ax}\ \isavar{wac}\ \isavar{P}\ \isavar{{\isasymGamma}}\ \isavar{a}}%
}%
\SNIP{Hybrids-Paper-Statements:thm:zd-eq-refl+1-0}{%
\isakeywordONE{thm}\isamarkupfalse%
\ zd{\isacharunderscore}{\kern0pt}eq{\isacharunderscore}{\kern0pt}refl%
\isanewline%
}%
\SNIP{Hybrids-Paper-Statements:thm:zd-eq-refl+1-1}{%
\isa{\isaconst{gz{\isacharunderscore}{\kern0pt}zder}\ \isavar{Dn}\ \isavar{Ax}\ \isavar{wac}\ \isavar{P}\ \isavar{{\isasymGamma}}\ {\isacharparenleft}{\kern0pt}\isavar{a}\ \isactrlbold {\isacharequal}{\kern0pt}\ \isavar{a}{\isacharparenright}{\kern0pt}}%
}%
\SNIP{Hybrids-Paper-Statements:thm:zd-eq-subs+1-0}{%
\isakeywordONE{thm}\isamarkupfalse%
\ zd{\isacharunderscore}{\kern0pt}eq{\isacharunderscore}{\kern0pt}subs%
\isanewline%
}%
\SNIP{Hybrids-Paper-Statements:thm:zd-eq-subs+1-1}{%
\isa{{\isasymlbrakk}\isavar{P}\ {\isasymC}{\isasymlbrakk}\isavar{{\isasymGamma}}\ {\isasymturnstile}\ \isavar{a}\ \isactrlbold {\isacharequal}{\kern0pt}\ \isavar{b}{\isasymrbrakk}{\isacharsemicolon}{\kern0pt}\ \isavar{P}\ {\isasymC}{\isasymlbrakk}\isavar{{\isasymGamma}}\ {\isasymturnstile}\ {\isacharbrackleft}{\kern0pt}\isavar{i}{\isasymZpinj}\isavar{a}{\isacharbrackright}{\kern0pt}\isavar{c}{\isasymrbrakk}{\isasymrbrakk}\ {\isasymLongrightarrow}\ \isaconst{gz{\isacharunderscore}{\kern0pt}zder}\ \isavar{Dn}\ \isavar{Ax}\ \isavar{wac}\ \isavar{P}\ \isavar{{\isasymGamma}}\ {\isacharparenleft}{\kern0pt}{\isacharbrackleft}{\kern0pt}\isavar{i}{\isasymZpinj}\isavar{b}{\isacharbrackright}{\kern0pt}\isavar{c}{\isacharparenright}{\kern0pt}}%
}%
\SNIP{Hybrids-Paper-Statements:thm:zd-eq-sym+1-0}{%
\isakeywordONE{thm}\isamarkupfalse%
\ zd{\isacharunderscore}{\kern0pt}eq{\isacharunderscore}{\kern0pt}sym%
\isanewline%
}%
\SNIP{Hybrids-Paper-Statements:thm:zd-eq-sym+1-1}{%
\isa{\isavar{P}\ {\isasymC}{\isasymlbrakk}\isavar{{\isasymGamma}}\ {\isasymturnstile}\ \isavar{a}\ \isactrlbold {\isacharequal}{\kern0pt}\ \isavar{b}{\isasymrbrakk}\ {\isasymLongrightarrow}\ \isaconst{gz{\isacharunderscore}{\kern0pt}zder}\ \isavar{Dn}\ \isavar{Ax}\ \isavar{wac}\ \isavar{P}\ \isavar{{\isasymGamma}}\ {\isacharparenleft}{\kern0pt}\isavar{b}\ \isactrlbold {\isacharequal}{\kern0pt}\ \isavar{a}{\isacharparenright}{\kern0pt}}%
}%
\SNIP{Hybrids-Paper-Statements:thm:zd-eq-trans+1-0}{%
\isakeywordONE{thm}\isamarkupfalse%
\ zd{\isacharunderscore}{\kern0pt}eq{\isacharunderscore}{\kern0pt}trans%
\isanewline%
}%
\SNIP{Hybrids-Paper-Statements:thm:zd-eq-trans+1-1}{%
\isa{{\isasymlbrakk}\isavar{P}\ {\isasymC}{\isasymlbrakk}\isavar{{\isasymGamma}}\ {\isasymturnstile}\ \isavar{a}\ \isactrlbold {\isacharequal}{\kern0pt}\ \isavar{b}{\isasymrbrakk}{\isacharsemicolon}{\kern0pt}\ \isavar{P}\ {\isasymC}{\isasymlbrakk}\isavar{{\isasymGamma}}\ {\isasymturnstile}\ \isavar{b}\ \isactrlbold {\isacharequal}{\kern0pt}\ \isavar{c}{\isasymrbrakk}{\isasymrbrakk}\ {\isasymLongrightarrow}\ \isaconst{gz{\isacharunderscore}{\kern0pt}zder}\ \isavar{Dn}\ \isavar{Ax}\ \isavar{wac}\ \isavar{P}\ \isavar{{\isasymGamma}}\ {\isacharparenleft}{\kern0pt}\isavar{a}\ \isactrlbold {\isacharequal}{\kern0pt}\ \isavar{c}{\isacharparenright}{\kern0pt}}%
}%
\SNIP{Hybrids-Paper-Statements:thm:zd-exE+1-0}{%
\isakeywordONE{thm}\isamarkupfalse%
\ zd{\isacharunderscore}{\kern0pt}exE%
\isanewline%
}%
\SNIP{Hybrids-Paper-Statements:thm:zd-exE+1-1}{%
\isa{{\isasymlbrakk}\isavar{P}\ {\isasymC}{\isasymlbrakk}\isavar{{\isasymGamma}}\ {\isasymturnstile}\ \isactrlbold {\isasymnot}\isaconst{trm{\isacharunderscore}{\kern0pt}all{\isacharunderscore}{\kern0pt}prim{\isachardot}{\kern0pt}trmAll}\ {\isadigit{1}}{\isadigit{1}}\ {\isacharparenleft}{\kern0pt}\isactrlbold {\isasymnot}\isavar{b}{\isacharparenright}{\kern0pt}{\isasymrbrakk}{\isacharsemicolon}{\kern0pt}\ \isavar{P}\ {\isasymC}{\isasymlbrakk}\isavar{b}\ {\isasymtriangleright}\ {\isasymupharpoonleft}\isavar{{\isasymGamma}}\ {\isasymturnstile}\ {\isasymupharpoonleft}\isavar{c}{\isasymrbrakk}{\isasymrbrakk}\ {\isasymLongrightarrow}\ \isaconst{gz{\isacharunderscore}{\kern0pt}zder}\ \isavar{Dn}\ \isavar{Ax}\ \isavar{wac}\ \isavar{P}\ \isavar{{\isasymGamma}}\ \isavar{c}}%
}%
\SNIP{Hybrids-Paper-Statements:thm:zd-exI+1-0}{%
\isakeywordONE{thm}\isamarkupfalse%
\ zd{\isacharunderscore}{\kern0pt}exI%
\isanewline%
}%
\SNIP{Hybrids-Paper-Statements:thm:zd-exI+1-1}{%
\isa{\isavar{P}\ {\isasymC}{\isasymlbrakk}\isavar{{\isasymGamma}}\ {\isasymturnstile}\ \isaconst{binst}\ \isavar{a}\ \isavar{b}{\isasymrbrakk}\ {\isasymLongrightarrow}\ \isaconst{gz{\isacharunderscore}{\kern0pt}zder}\ \isavar{Dn}\ \isavar{Ax}\ \isavar{wac}\ \isavar{P}\ \isavar{{\isasymGamma}}\ {\isacharparenleft}{\kern0pt}\isactrlbold {\isasymnot}\isaconst{trm{\isacharunderscore}{\kern0pt}all{\isacharunderscore}{\kern0pt}prim{\isachardot}{\kern0pt}trmAll}\ {\isadigit{1}}{\isadigit{1}}\ {\isacharparenleft}{\kern0pt}\isactrlbold {\isasymnot}\isavar{b}{\isacharparenright}{\kern0pt}{\isacharparenright}{\kern0pt}}%
}%
\SNIP{Hybrids-Paper-Statements:thm:zd-hyp+1-0}{%
\isakeywordONE{thm}\isamarkupfalse%
\ zd{\isacharunderscore}{\kern0pt}hyp%
\isanewline%
}%
\SNIP{Hybrids-Paper-Statements:thm:zd-hyp+1-1}{%
\isa{\isaconst{gz{\isacharunderscore}{\kern0pt}zder}\ \isavar{Dn}\ \isavar{Ax}\ \isavar{wac}\ \isavar{P}\ {\isacharparenleft}{\kern0pt}\isavar{a}\ {\isasymtriangleright}\ \isavar{{\isasymGamma}}{\isacharparenright}{\kern0pt}\ \isavar{a}}%
}%
\SNIP{Hybrids-Paper-Statements:thm:zd-negI+1-0}{%
\isakeywordONE{thm}\isamarkupfalse%
\ zd{\isacharunderscore}{\kern0pt}negI%
\isanewline%
}%
\SNIP{Hybrids-Paper-Statements:thm:zd-negI+1-1}{%
\isa{{\isasymlbrakk}\isavar{P}\ {\isasymC}{\isasymlbrakk}\isavar{a}\ {\isasymtriangleright}\ \isavar{{\isasymGamma}}\ {\isasymturnstile}\ \isavar{b}{\isasymrbrakk}{\isacharsemicolon}{\kern0pt}\ \isavar{P}\ {\isasymC}{\isasymlbrakk}\isavar{a}\ {\isasymtriangleright}\ \isavar{{\isasymGamma}}\ {\isasymturnstile}\ \isactrlbold {\isasymnot}\isavar{b}{\isasymrbrakk}{\isacharsemicolon}{\kern0pt}\ \isavar{Dn}\ \isavar{a}{\isasymrbrakk}\ {\isasymLongrightarrow}\ \isaconst{gz{\isacharunderscore}{\kern0pt}zder}\ \isavar{Dn}\ \isavar{Ax}\ \isavar{wac}\ \isavar{P}\ \isavar{{\isasymGamma}}\ {\isacharparenleft}{\kern0pt}\isactrlbold {\isasymnot}\isavar{a}{\isacharparenright}{\kern0pt}}%
}%
\SNIP{Hybrids-Paper-Statements:thm:zd-subs+1-0}{%
\isakeywordONE{thm}\isamarkupfalse%
\ zd{\isacharunderscore}{\kern0pt}subs%
\isanewline%
}%
\SNIP{Hybrids-Paper-Statements:thm:zd-subs+1-1}{%
\isa{\isavar{P}\ {\isasymC}{\isasymlbrakk}\isavar{{\isasymGamma}}\ {\isasymturnstile}\ \isavar{c}{\isasymrbrakk}\ {\isasymLongrightarrow}\ \isaconst{gz{\isacharunderscore}{\kern0pt}zder}\ \isavar{Dn}\ \isavar{Ax}\ \isavar{wac}\ \isavar{P}\ {\isacharparenleft}{\kern0pt}\isavar{M}\ {\isasymdownharpoonright}\ \isavar{{\isasymGamma}}{\isacharparenright}{\kern0pt}\ {\isacharparenleft}{\kern0pt}\isavar{M}\ {\isasymdownharpoonright}\ \isavar{c}{\isacharparenright}{\kern0pt}}%
}%
\SNIP{Hybrids-Paper-Statements:thm:zd-wk1+1-0}{%
\isakeywordONE{thm}\isamarkupfalse%
\ zd{\isacharunderscore}{\kern0pt}wk{\isadigit{1}}%
\isanewline%
}%
\SNIP{Hybrids-Paper-Statements:thm:zd-wk1+1-1}{%
\isa{\isavar{P}\ {\isasymC}{\isasymlbrakk}\isavar{{\isasymGamma}}\ {\isasymturnstile}\ \isavar{c}{\isasymrbrakk}\ {\isasymLongrightarrow}\ \isaconst{gz{\isacharunderscore}{\kern0pt}zder}\ \isavar{Dn}\ \isavar{Ax}\ \isavar{wac}\ \isavar{P}\ {\isacharparenleft}{\kern0pt}\isavar{a}\ {\isasymtriangleright}\ \isavar{{\isasymGamma}}{\isacharparenright}{\kern0pt}\ \isavar{c}}%
}%
\SNIP{Hybrids-Paper-Statements:context:hat-full+1-0}{%
\isakeywordONE{context}\isamarkupfalse%
\ hat{\isacharunderscore}{\kern0pt}full%
}%
\SNIP{Hybrids-Paper-Statements:thm:hat-full-ati+1-0}{%
\isakeywordONE{thm}\isamarkupfalse%
\ hat{\isacharunderscore}{\kern0pt}full{\isacharunderscore}{\kern0pt}ati%
\isanewline%
}%
\SNIP{Hybrids-Paper-Statements:thm:hat-full-ati+1-1}{%
\isa{{\isasymlbrakk}\isaconst{hat{\isacharunderscore}{\kern0pt}full}\ \isavar{sS}\ \isavar{sEq}\ \isavar{sMem}\ \isavar{sAll}\ \isavar{W}\ \isavar{HS}\ \isavar{ent}\ \isavar{sPair}\ \isavar{sUni}\ \isavar{sSep}\ \isavar{sEmp}\ \isavar{sRep}\ \isavar{sPow}\ \isavar{sOmg}{\isacharsemicolon}{\kern0pt}\ \isaconst{wfcW}\ \isavar{W}\ \isavar{{\isasymGamma}}{\isacharsemicolon}{\kern0pt}\ \isavar{ent}\ \isavar{{\isasymGamma}}\ {\isacharparenleft}{\kern0pt}\isactrlbold A\ \isactrlbold {\isasymcdot}\ {\isacharparenleft}{\kern0pt}\isactrlbold {\isasymlambda}{\isacharparenleft}{\kern0pt}{\isacharparenleft}{\kern0pt}{\isasymupharpoonleft}\isavar{f}{\isacharparenright}{\kern0pt}\ \isactrlbold {\isasymcdot}\ \isactrlbold v\isactrlsub {\isadigit{0}}\ \isactrlbold B{\isacharparenright}{\kern0pt}{\isacharparenright}{\kern0pt}{\isacharparenright}{\kern0pt}{\isasymrbrakk}\ {\isasymLongrightarrow}\ \isavar{ent}\ \isavar{{\isasymGamma}}\ {\isacharparenleft}{\kern0pt}\isactrlbold A\ \isactrlbold {\isasymcdot}\ \isavar{f}\ \isactrlbold B{\isacharparenright}{\kern0pt}}%
}%
\SNIP{Hybrids-Paper-Statements:context:hat-kit+1-0}{%
\isakeywordONE{context}\isamarkupfalse%
\ hat{\isacharunderscore}{\kern0pt}kit%
}%
\SNIP{Hybrids-Paper-Statements:thm:hat-on-inj+1-0}{%
\isakeywordONE{thm}\isamarkupfalse%
\ hat{\isacharunderscore}{\kern0pt}on{\isacharunderscore}{\kern0pt}inj%
\isanewline%
}%
\SNIP{Hybrids-Paper-Statements:thm:hat-on-inj+1-1}{%
\isa{{\isasymlbrakk}\isaconst{hat{\isacharunderscore}{\kern0pt}kit}\ \isavar{sS}\ \isavar{sEq}\ \isavar{sMem}\ \isavar{sAll}\ \isavar{W}\ \isavar{HS}\ \isavar{ent}\ \isavar{sPair}\ \isavar{sUni}\ \isavar{sSep}\ \isavar{sEmp}\ \isavar{sRep}\ \isavar{sPow}\ \isavar{sOmg}{\isacharsemicolon}{\kern0pt}\ \isaconst{wfcW}\ \isavar{W}\ \isavar{{\isasymGamma}}{\isacharsemicolon}{\kern0pt}\ \isavar{ent}\ \isavar{{\isasymGamma}}\ {\isacharparenleft}{\kern0pt}\isavar{m}\ \isactrlbold N{\isacharparenright}{\kern0pt}{\isacharsemicolon}{\kern0pt}\ \isavar{ent}\ \isavar{{\isasymGamma}}\ {\isacharparenleft}{\kern0pt}\isavar{n}\ \isactrlbold N{\isacharparenright}{\kern0pt}{\isacharsemicolon}{\kern0pt}\ \isavar{ent}\ \isavar{{\isasymGamma}}\ {\isacharparenleft}{\kern0pt}\isavar{sEq}\ {\isacharparenleft}{\kern0pt}\isaconst{hat{\isacharunderscore}{\kern0pt}kit{\isachardot}{\kern0pt}hat{\isacharunderscore}{\kern0pt}on}\ \isavar{sPair}\ \isavar{sUni}\ \isavar{sSep}\ \isavar{sEmp}\ \isavar{sRep}\ \isavar{m}{\isacharparenright}{\kern0pt}\ {\isacharparenleft}{\kern0pt}\isaconst{hat{\isacharunderscore}{\kern0pt}kit{\isachardot}{\kern0pt}hat{\isacharunderscore}{\kern0pt}on}\ \isavar{sPair}\ \isavar{sUni}\ \isavar{sSep}\ \isavar{sEmp}\ \isavar{sRep}\ \isavar{n}{\isacharparenright}{\kern0pt}{\isacharparenright}{\kern0pt}{\isasymrbrakk}\ {\isasymLongrightarrow}\ \isavar{ent}\ \isavar{{\isasymGamma}}\ {\isacharparenleft}{\kern0pt}\isavar{m}\ \isactrlbold {\isacharequal}{\kern0pt}\ \isavar{n}{\isacharparenright}{\kern0pt}}%
}%
\SNIP{Hybrids-Paper-Statements:context:oga+6-0}{%
\isakeywordONE{context}\isamarkupfalse%
\ oga%
}%
\SNIP{Hybrids-Paper-Statements:thm:hat-oga-cert-unsound+1-0}{%
\isakeywordONE{thm}\isamarkupfalse%
\ hat{\isacharunderscore}{\kern0pt}oga{\isacharunderscore}{\kern0pt}cert{\isacharunderscore}{\kern0pt}unsound%
\isanewline%
}%
\SNIP{Hybrids-Paper-Statements:thm:hat-oga-cert-unsound+1-1}{%
\isa{{\isasymlbrakk}{\isasymAnd}\isabound{w}{\isachardot}{\kern0pt}\ \isavar{Tr}\ {\isacharparenleft}{\kern0pt}\isactrlbold A\ \isactrlbold {\isasymcdot}\ \isabound{w}{\isacharparenright}{\kern0pt}\ {\isasymLongrightarrow}\ {\isacharbraceleft}{\kern0pt}{\isacharbar}{\kern0pt}\isactrlbold v\isactrlsub {\isadigit{0}}\ \isactrlbold N{\isacharbar}{\kern0pt}{\isacharbraceright}{\kern0pt}\ {\isasymturnstile}\ {\isacharparenleft}{\kern0pt}{\isasymupharpoonleft}\isabound{w}{\isacharparenright}{\kern0pt}\ \isactrlbold {\isasymcdot}\ \isactrlbold v\isactrlsub {\isadigit{0}}{\isacharsemicolon}{\kern0pt}\ {\isasymAnd}\isabound{w}{\isachardot}{\kern0pt}\ \isavar{Fa}\ {\isacharparenleft}{\kern0pt}\isactrlbold A\ \isactrlbold {\isasymcdot}\ \isabound{w}{\isacharparenright}{\kern0pt}\ {\isasymLongrightarrow}\ {\isasymexists}\isabound{n}{\isachardot}{\kern0pt}\ \isavar{Fa}\ {\isacharparenleft}{\kern0pt}\isabound{w}\ \isactrlbold {\isasymcdot}\ {\isacharparenleft}{\kern0pt}\isactrlbold n\isabound{n}{\isacharparenright}{\kern0pt}{\isacharparenright}{\kern0pt}{\isacharsemicolon}{\kern0pt}\ {\isasymAnd}\isabound{a}\ \isabound{b}{\isachardot}{\kern0pt}\ \isavar{Tr}\ {\isacharparenleft}{\kern0pt}\isabound{a}\ \isactrlbold {\isasymor}\ \isabound{b}{\isacharparenright}{\kern0pt}\ {\isasymLongrightarrow}\ \isavar{Tr}\ \isabound{a}\ {\isasymor}\ \isavar{Tr}\ \isabound{b}{\isacharsemicolon}{\kern0pt}\ {\isasymAnd}\isabound{a}{\isachardot}{\kern0pt}\ \isavar{Tr}\ {\isacharparenleft}{\kern0pt}\isactrlbold {\isasymnot}\isabound{a}{\isacharparenright}{\kern0pt}\ {\isasymLongrightarrow}\ \isavar{Fa}\ \isabound{a}{\isacharsemicolon}{\kern0pt}\ {\isasymAnd}\isabound{t}{\isachardot}{\kern0pt}\ \isavar{Fa}\ \isabound{t}\ {\isasymLongrightarrow}\ {\isasymnot}\ \isavar{Tr}\ \isabound{t}{\isacharsemicolon}{\kern0pt}\ {\isasymAnd}\isabound{c}{\isachardot}{\kern0pt}\ \isaconst{prf{\isacharunderscore}{\kern0pt}derives{\isachardot}{\kern0pt}entails}\ \isaconst{rga{\isachardot}{\kern0pt}derives}\ {\isasymemptyset}\ \isabound{c}\ {\isasymLongrightarrow}\ \isavar{Tr}\ \isabound{c}{\isasymrbrakk}\ {\isasymLongrightarrow}\ {\isasymexists}\isabound{c}{\isachardot}{\kern0pt}\ \isaconst{wft}\ \isabound{c}\ {\isasymand}\ \isaconst{Syntax{\isacharunderscore}{\kern0pt}Term{\isachardot}{\kern0pt}closed}\ \isabound{c}\ {\isasymand}\ {\isasymemptyset}\ {\isasymturnstile}\ \isabound{c}\ {\isasymand}\ {\isasymnot}\ \isavar{Tr}\ \isabound{c}}%
}%
\SNIP{Hybrids-Paper-Statements:thm:hat-oga-cert-unsound-witness+1-0}{%
\isakeywordONE{thm}\isamarkupfalse%
\ hat{\isacharunderscore}{\kern0pt}oga{\isacharunderscore}{\kern0pt}cert{\isacharunderscore}{\kern0pt}unsound{\isacharunderscore}{\kern0pt}witness%
\isanewline%
}%
\SNIP{Hybrids-Paper-Statements:thm:hat-oga-cert-unsound-witness+1-1}{%
\isa{{\isasymlbrakk}{\isasymAnd}\isabound{w}{\isachardot}{\kern0pt}\ \isavar{Tr}\ {\isacharparenleft}{\kern0pt}\isactrlbold A\ \isactrlbold {\isasymcdot}\ \isabound{w}{\isacharparenright}{\kern0pt}\ {\isasymLongrightarrow}\ {\isacharbraceleft}{\kern0pt}{\isacharbar}{\kern0pt}\isactrlbold v\isactrlsub {\isadigit{0}}\ \isactrlbold N{\isacharbar}{\kern0pt}{\isacharbraceright}{\kern0pt}\ {\isasymturnstile}\ {\isacharparenleft}{\kern0pt}{\isasymupharpoonleft}\isabound{w}{\isacharparenright}{\kern0pt}\ \isactrlbold {\isasymcdot}\ \isactrlbold v\isactrlsub {\isadigit{0}}{\isacharsemicolon}{\kern0pt}\ {\isasymAnd}\isabound{w}{\isachardot}{\kern0pt}\ \isavar{Fa}\ {\isacharparenleft}{\kern0pt}\isactrlbold A\ \isactrlbold {\isasymcdot}\ \isabound{w}{\isacharparenright}{\kern0pt}\ {\isasymLongrightarrow}\ {\isasymexists}\isabound{n}{\isachardot}{\kern0pt}\ \isavar{Fa}\ {\isacharparenleft}{\kern0pt}\isabound{w}\ \isactrlbold {\isasymcdot}\ {\isacharparenleft}{\kern0pt}\isactrlbold n\isabound{n}{\isacharparenright}{\kern0pt}{\isacharparenright}{\kern0pt}{\isacharsemicolon}{\kern0pt}\ {\isasymAnd}\isabound{a}\ \isabound{b}{\isachardot}{\kern0pt}\ \isavar{Tr}\ {\isacharparenleft}{\kern0pt}\isabound{a}\ \isactrlbold {\isasymor}\ \isabound{b}{\isacharparenright}{\kern0pt}\ {\isasymLongrightarrow}\ \isavar{Tr}\ \isabound{a}\ {\isasymor}\ \isavar{Tr}\ \isabound{b}{\isacharsemicolon}{\kern0pt}\ {\isasymAnd}\isabound{a}{\isachardot}{\kern0pt}\ \isavar{Tr}\ {\isacharparenleft}{\kern0pt}\isactrlbold {\isasymnot}\isabound{a}{\isacharparenright}{\kern0pt}\ {\isasymLongrightarrow}\ \isavar{Fa}\ \isabound{a}{\isacharsemicolon}{\kern0pt}\ {\isasymAnd}\isabound{t}{\isachardot}{\kern0pt}\ \isavar{Fa}\ \isabound{t}\ {\isasymLongrightarrow}\ {\isasymnot}\ \isavar{Tr}\ \isabound{t}{\isacharsemicolon}{\kern0pt}\ {\isasymAnd}\isabound{c}{\isachardot}{\kern0pt}\ \isaconst{prf{\isacharunderscore}{\kern0pt}derives{\isachardot}{\kern0pt}entails}\ \isaconst{rga{\isachardot}{\kern0pt}derives}\ {\isasymemptyset}\ \isabound{c}\ {\isasymLongrightarrow}\ \isavar{Tr}\ \isabound{c}{\isasymrbrakk}\ {\isasymLongrightarrow}\ {\isasymexists}\isabound{x}{\isachardot}{\kern0pt}\ \isabound{x}\ {\isasymin}\ {\isacharminus}{\kern0pt}\ \isaconst{diagK}\ {\isasymand}\ {\isasymemptyset}\ {\isasymturnstile}\ \isactrlbold A\ \isactrlbold {\isasymcdot}\ \isaconst{rga{\isachardot}{\kern0pt}ofam}\ \isabound{x}\ \isactrlbold B\ {\isasymand}\ {\isasymnot}\ \isavar{Tr}\ {\isacharparenleft}{\kern0pt}\isactrlbold A\ \isactrlbold {\isasymcdot}\ \isaconst{rga{\isachardot}{\kern0pt}ofam}\ \isabound{x}\ \isactrlbold B{\isacharparenright}{\kern0pt}\ {\isasymor}\ \isabound{x}\ {\isasymnotin}\ {\isacharminus}{\kern0pt}\ \isaconst{diagK}\ {\isasymand}\ {\isasymemptyset}\ {\isasymturnstile}\ \isaconst{rga{\isachardot}{\kern0pt}ouniv}\ \isabound{x}\ {\isasymand}\ {\isasymnot}\ \isavar{Tr}\ {\isacharparenleft}{\kern0pt}\isaconst{rga{\isachardot}{\kern0pt}ouniv}\ \isabound{x}{\isacharparenright}{\kern0pt}}%
}%
\SNIP{Hybrids-Paper-Statements:thm:hat-oga-into+1-0}{%
\isakeywordONE{thm}\isamarkupfalse%
\ hat{\isacharunderscore}{\kern0pt}oga{\isacharunderscore}{\kern0pt}into%
\isanewline%
}%
\SNIP{Hybrids-Paper-Statements:thm:hat-oga-into+1-1}{%
\isa{{\isasymlbrakk}\isaconst{gcalc{\isacharunderscore}{\kern0pt}sig}\ \isavar{Ws}\ \isavar{Hs}\ \isavar{E}{\isacharsemicolon}{\kern0pt}\ {\isasymAnd}\isabound{{\isasymGamma}}\ \isabound{u}{\isachardot}{\kern0pt}\ {\isasymlbrakk}\isaconst{wfc}\ \isabound{{\isasymGamma}}{\isacharsemicolon}{\kern0pt}\ \isavar{E}\ \isabound{{\isasymGamma}}\ {\isacharparenleft}{\kern0pt}\isactrlbold A\ \isactrlbold {\isasymcdot}\ {\isacharparenleft}{\kern0pt}\isactrlbold {\isasymlambda}{\isacharparenleft}{\kern0pt}{\isacharparenleft}{\kern0pt}{\isasymupharpoonleft}\isabound{u}{\isacharparenright}{\kern0pt}\ \isactrlbold {\isasymcdot}\ \isactrlbold v\isactrlsub {\isadigit{0}}\ \isactrlbold B{\isacharparenright}{\kern0pt}{\isacharparenright}{\kern0pt}{\isacharparenright}{\kern0pt}{\isasymrbrakk}\ {\isasymLongrightarrow}\ \isavar{E}\ \isabound{{\isasymGamma}}\ {\isacharparenleft}{\kern0pt}\isactrlbold A\ \isactrlbold {\isasymcdot}\ \isabound{u}\ \isactrlbold B{\isacharparenright}{\kern0pt}{\isacharsemicolon}{\kern0pt}\ \isavar{{\isasymGamma}}\ {\isasymturnstile}\ \isavar{c}{\isasymrbrakk}\ {\isasymLongrightarrow}\ \isavar{E}\ \isavar{{\isasymGamma}}\ \isavar{c}}%
}%
\SNIP{Hybrids-Paper-Statements:thm:hat-oga-not-cert-sound+1-0}{%
\isakeywordONE{thm}\isamarkupfalse%
\ hat{\isacharunderscore}{\kern0pt}oga{\isacharunderscore}{\kern0pt}not{\isacharunderscore}{\kern0pt}cert{\isacharunderscore}{\kern0pt}sound%
\isanewline%
}%
\SNIP{Hybrids-Paper-Statements:thm:hat-oga-not-cert-sound+1-1}{%
\isa{{\isasymlbrakk}{\isasymAnd}\isabound{w}{\isachardot}{\kern0pt}\ \isavar{Tr}\ {\isacharparenleft}{\kern0pt}\isactrlbold A\ \isactrlbold {\isasymcdot}\ \isabound{w}{\isacharparenright}{\kern0pt}\ {\isasymLongrightarrow}\ {\isacharbraceleft}{\kern0pt}{\isacharbar}{\kern0pt}\isactrlbold v\isactrlsub {\isadigit{0}}\ \isactrlbold N{\isacharbar}{\kern0pt}{\isacharbraceright}{\kern0pt}\ {\isasymturnstile}\ {\isacharparenleft}{\kern0pt}{\isasymupharpoonleft}\isabound{w}{\isacharparenright}{\kern0pt}\ \isactrlbold {\isasymcdot}\ \isactrlbold v\isactrlsub {\isadigit{0}}{\isacharsemicolon}{\kern0pt}\ {\isasymAnd}\isabound{w}{\isachardot}{\kern0pt}\ \isavar{Fa}\ {\isacharparenleft}{\kern0pt}\isactrlbold A\ \isactrlbold {\isasymcdot}\ \isabound{w}{\isacharparenright}{\kern0pt}\ {\isasymLongrightarrow}\ {\isasymexists}\isabound{n}{\isachardot}{\kern0pt}\ \isavar{Fa}\ {\isacharparenleft}{\kern0pt}\isabound{w}\ \isactrlbold {\isasymcdot}\ {\isacharparenleft}{\kern0pt}\isactrlbold n\isabound{n}{\isacharparenright}{\kern0pt}{\isacharparenright}{\kern0pt}{\isacharsemicolon}{\kern0pt}\ {\isasymAnd}\isabound{a}\ \isabound{b}{\isachardot}{\kern0pt}\ \isavar{Tr}\ {\isacharparenleft}{\kern0pt}\isabound{a}\ \isactrlbold {\isasymor}\ \isabound{b}{\isacharparenright}{\kern0pt}\ {\isasymLongrightarrow}\ \isavar{Tr}\ \isabound{a}\ {\isasymor}\ \isavar{Tr}\ \isabound{b}{\isacharsemicolon}{\kern0pt}\ {\isasymAnd}\isabound{a}{\isachardot}{\kern0pt}\ \isavar{Tr}\ {\isacharparenleft}{\kern0pt}\isactrlbold {\isasymnot}\isabound{a}{\isacharparenright}{\kern0pt}\ {\isasymLongrightarrow}\ \isavar{Fa}\ \isabound{a}{\isacharsemicolon}{\kern0pt}\ {\isasymAnd}\isabound{t}{\isachardot}{\kern0pt}\ \isavar{Fa}\ \isabound{t}\ {\isasymLongrightarrow}\ {\isasymnot}\ \isavar{Tr}\ \isabound{t}{\isasymrbrakk}\ {\isasymLongrightarrow}\ {\isasymnot}\ {\isacharparenleft}{\kern0pt}{\isasymforall}\isabound{c}{\isachardot}{\kern0pt}\ {\isasymemptyset}\ {\isasymturnstile}\ \isabound{c}\ {\isasymlongrightarrow}\ \isavar{Tr}\ \isabound{c}{\isacharparenright}{\kern0pt}}%
}%
\SNIP{Hybrids-Paper-Statements:thm:hat-oga-valid-into+1-0}{%
\isakeywordONE{thm}\isamarkupfalse%
\ hat{\isacharunderscore}{\kern0pt}oga{\isacharunderscore}{\kern0pt}valid{\isacharunderscore}{\kern0pt}into%
\isanewline%
}%
\SNIP{Hybrids-Paper-Statements:thm:hat-oga-valid-into+1-1}{%
\isa{{\isasymlbrakk}\isaconst{gcalc{\isacharunderscore}{\kern0pt}sig}\ \isavar{Ws}\ \isavar{Hs}\ \isavar{E}{\isacharsemicolon}{\kern0pt}\ {\isasymAnd}\isabound{{\isasymGamma}}\ \isabound{u}{\isachardot}{\kern0pt}\ {\isasymlbrakk}\isaconst{wfc}\ \isabound{{\isasymGamma}}{\isacharsemicolon}{\kern0pt}\ \isavar{E}\ \isabound{{\isasymGamma}}\ {\isacharparenleft}{\kern0pt}\isactrlbold A\ \isactrlbold {\isasymcdot}\ {\isacharparenleft}{\kern0pt}\isactrlbold {\isasymlambda}{\isacharparenleft}{\kern0pt}{\isacharparenleft}{\kern0pt}{\isasymupharpoonleft}\isabound{u}{\isacharparenright}{\kern0pt}\ \isactrlbold {\isasymcdot}\ \isactrlbold v\isactrlsub {\isadigit{0}}\ \isactrlbold B{\isacharparenright}{\kern0pt}{\isacharparenright}{\kern0pt}{\isacharparenright}{\kern0pt}{\isasymrbrakk}\ {\isasymLongrightarrow}\ \isavar{E}\ \isabound{{\isasymGamma}}\ {\isacharparenleft}{\kern0pt}\isactrlbold A\ \isactrlbold {\isasymcdot}\ \isabound{u}\ \isactrlbold B{\isacharparenright}{\kern0pt}{\isacharsemicolon}{\kern0pt}\ \isaconst{valid}\ \isavar{P}{\isacharsemicolon}{\kern0pt}\ \isavar{P}\ {\isasymC}{\isasymlbrakk}\isavar{H}\ {\isasymturnstile}\ \isavar{c}{\isasymrbrakk}{\isasymrbrakk}\ {\isasymLongrightarrow}\ \isavar{E}\ {\isacharparenleft}{\kern0pt}\isaconst{ffilter}\ \isaconst{wft}\ \isavar{H}{\isacharparenright}{\kern0pt}\ \isavar{c}}%
}%
\SNIP{Hybrids-Paper-Statements:thm:gpg-codeval-N-oga+1-0}{%
\isakeywordONE{thm}\isamarkupfalse%
\ gpg{\isacharunderscore}{\kern0pt}codeval{\isacharunderscore}{\kern0pt}N{\isacharunderscore}{\kern0pt}oga%
\isanewline%
}%
\SNIP{Hybrids-Paper-Statements:thm:gpg-codeval-N-oga+1-1}{%
\isa{\isaconst{gml{\isacharunderscore}{\kern0pt}der}\ {\isacharparenleft}{\kern0pt}\isaconst{JEl}\ {\isacharbrackleft}{\kern0pt}{\isacharbrackright}{\kern0pt}\ \isavar{c}\ \isaconst{gmlNat}{\isacharparenright}{\kern0pt}\ {\isasymLongrightarrow}\ {\isasymexists}{\isacharbang}{\kern0pt}\isabound{n}{\isachardot}{\kern0pt}\ \isaconst{prf{\isacharunderscore}{\kern0pt}derives{\isachardot}{\kern0pt}entails}\ \isaconst{rga{\isachardot}{\kern0pt}derives}\ {\isasymemptyset}\ {\isacharparenleft}{\kern0pt}\isaconst{rga{\isachardot}{\kern0pt}cmVal}\ {\isacharparenleft}{\kern0pt}\isaconst{rga{\isachardot}{\kern0pt}gmkC}\ {\isacharparenleft}{\kern0pt}\isaconst{gms{\isacharunderscore}{\kern0pt}erO}\ \isavar{c}{\isacharparenright}{\kern0pt}\ {\isacharbrackleft}{\kern0pt}{\isacharbrackright}{\kern0pt}{\isacharparenright}{\kern0pt}\ {\isacharparenleft}{\kern0pt}\isactrlbold n\isabound{n}{\isacharparenright}{\kern0pt}{\isacharparenright}{\kern0pt}}%
}%
\SNIP{Hybrids-Paper-Statements:thm:gpg-codeval-fun-oga+1-0}{%
\isakeywordONE{thm}\isamarkupfalse%
\ gpg{\isacharunderscore}{\kern0pt}codeval{\isacharunderscore}{\kern0pt}fun{\isacharunderscore}{\kern0pt}oga%
\isanewline%
}%
\SNIP{Hybrids-Paper-Statements:thm:gpg-codeval-fun-oga+1-1}{%
\isa{\isaconst{gml{\isacharunderscore}{\kern0pt}der}\ {\isacharparenleft}{\kern0pt}\isaconst{JEl}\ {\isacharbrackleft}{\kern0pt}{\isacharbrackright}{\kern0pt}\ \isavar{f}\ \isaconst{gpg{\isacharunderscore}{\kern0pt}ctl{\isacharunderscore}{\kern0pt}PiNN}{\isacharparenright}{\kern0pt}\ {\isasymLongrightarrow}\ {\isasymexists}{\isacharbang}{\kern0pt}\isabound{n}{\isachardot}{\kern0pt}\ \isaconst{prf{\isacharunderscore}{\kern0pt}derives{\isachardot}{\kern0pt}entails}\ \isaconst{rga{\isachardot}{\kern0pt}derives}\ {\isasymemptyset}\ {\isacharparenleft}{\kern0pt}\isaconst{rga{\isachardot}{\kern0pt}cmVal}\ {\isacharparenleft}{\kern0pt}\isaconst{rga{\isachardot}{\kern0pt}cmApp}\ {\isacharparenleft}{\kern0pt}\isaconst{rga{\isachardot}{\kern0pt}gmkC}\ {\isacharparenleft}{\kern0pt}\isaconst{gms{\isacharunderscore}{\kern0pt}erO}\ \isavar{f}{\isacharparenright}{\kern0pt}\ {\isacharbrackleft}{\kern0pt}{\isacharbrackright}{\kern0pt}{\isacharparenright}{\kern0pt}\ {\isacharparenleft}{\kern0pt}\isaconst{rga{\isachardot}{\kern0pt}cmNum}\ {\isacharparenleft}{\kern0pt}\isactrlbold n\isavar{m}{\isacharparenright}{\kern0pt}{\isacharparenright}{\kern0pt}{\isacharparenright}{\kern0pt}\ {\isacharparenleft}{\kern0pt}\isactrlbold n\isabound{n}{\isacharparenright}{\kern0pt}{\isacharparenright}{\kern0pt}}%
}%
\SNIP{Hybrids-Paper-Statements:thm:gpg-ctl-T-codeval-oga+1-0}{%
\isakeywordONE{thm}\isamarkupfalse%
\ gpg{\isacharunderscore}{\kern0pt}ctl{\isacharunderscore}{\kern0pt}T{\isacharunderscore}{\kern0pt}codeval{\isacharunderscore}{\kern0pt}oga%
\isanewline%
}%
\SNIP{Hybrids-Paper-Statements:thm:gpg-ctl-T-codeval-oga+1-1}{%
\isa{{\isacharparenleft}{\kern0pt}THE\ \isabound{n}{\isachardot}{\kern0pt}\ {\isasymemptyset}\ {\isasymturnstile}\ \isaconst{rga{\isachardot}{\kern0pt}cmVal}\ {\isacharparenleft}{\kern0pt}\isaconst{rga{\isachardot}{\kern0pt}gmkC}\ {\isacharparenleft}{\kern0pt}\isaconst{gms{\isacharunderscore}{\kern0pt}erO}\ \isaconst{gpg{\isacharunderscore}{\kern0pt}ctl{\isacharunderscore}{\kern0pt}T}{\isacharparenright}{\kern0pt}\ {\isacharbrackleft}{\kern0pt}{\isacharbrackright}{\kern0pt}{\isacharparenright}{\kern0pt}\ {\isacharparenleft}{\kern0pt}\isactrlbold n\isabound{n}{\isacharparenright}{\kern0pt}{\isacharparenright}{\kern0pt}\ {\isacharequal}{\kern0pt}\ {\isadigit{2}}}%
}%
\SNIP{Hybrids-Paper-Statements:thm:gpg-ctl-T-wrong-oga+1-0}{%
\isakeywordONE{thm}\isamarkupfalse%
\ gpg{\isacharunderscore}{\kern0pt}ctl{\isacharunderscore}{\kern0pt}T{\isacharunderscore}{\kern0pt}wrong{\isacharunderscore}{\kern0pt}oga%
\isanewline%
}%
\SNIP{Hybrids-Paper-Statements:thm:gpg-ctl-T-wrong-oga+1-1}{%
\isa{{\isasymnot}\ \isaconst{gml{\isacharunderscore}{\kern0pt}der}\ {\isacharparenleft}{\kern0pt}\isaconst{JElEq}\ {\isacharbrackleft}{\kern0pt}{\isacharbrackright}{\kern0pt}\ \isaconst{gpg{\isacharunderscore}{\kern0pt}ctl{\isacharunderscore}{\kern0pt}T}\ {\isacharparenleft}{\kern0pt}\isaconst{gmlSuc}\ \isaconst{gmlZero}{\isacharparenright}{\kern0pt}\ \isaconst{gmlNat}{\isacharparenright}{\kern0pt}}%
}%
\SNIP{Hybrids-Paper-Statements:thm:entails-embed+1-0}{%
\isakeywordONE{thm}\isamarkupfalse%
\ entails{\isacharunderscore}{\kern0pt}embed%
\isanewline%
}%
\SNIP{Hybrids-Paper-Statements:thm:entails-embed+1-1}{%
\isa{\isaconst{prf{\isacharunderscore}{\kern0pt}derives{\isachardot}{\kern0pt}entails}\ \isaconst{rga{\isachardot}{\kern0pt}derives}\ \isavar{{\isasymGamma}}\ \isavar{c}\ {\isasymLongrightarrow}\ \isavar{{\isasymGamma}}\ {\isasymturnstile}\ \isavar{c}}%
}%
\SNIP{Hybrids-Paper-Statements:thm:oga-entails-re+1-0}{%
\isakeywordONE{thm}\isamarkupfalse%
\ oga{\isacharunderscore}{\kern0pt}entails{\isacharunderscore}{\kern0pt}re%
\isanewline%
}%
\SNIP{Hybrids-Paper-Statements:thm:oga-entails-re+1-1}{%
\isa{\isaconst{renp}\ {\isacharparenleft}{\kern0pt}{\isasymlambda}\isabound{z}{\isachardot}{\kern0pt}\ \isaconst{decode}\ {\isacharparenleft}{\kern0pt}\isaconst{cpx}\ \isabound{z}{\isacharparenright}{\kern0pt}\ {\isasymturnstile}\ \isaconst{decode}\ {\isacharparenleft}{\kern0pt}\isaconst{cpy}\ \isabound{z}{\isacharparenright}{\kern0pt}{\isacharparenright}{\kern0pt}}%
}%
\SNIP{Hybrids-Paper-Statements:thm:omega-sound+2-0}{%
\isakeywordONE{thm}\isamarkupfalse%
\ omega{\isacharunderscore}{\kern0pt}sound%
\isanewline%
}%
\SNIP{Hybrids-Paper-Statements:thm:omega-sound+2-1}{%
\isa{{\isasymlbrakk}\isavar{{\isasymGamma}}\ {\isasymturnstile}\ \isavar{c}{\isacharsemicolon}{\kern0pt}\ \isaconst{wfc}\ \isavar{{\isasymGamma}}{\isacharsemicolon}{\kern0pt}\ {\isasymAnd}\isabound{g}{\isachardot}{\kern0pt}\ \isabound{g}\ {\isacharbar}{\kern0pt}{\isasymin}{\isacharbar}{\kern0pt}\ \isavar{{\isasymGamma}}\ {\isasymLongrightarrow}\ \isaconst{rga{\isachardot}{\kern0pt}omv}\ \isabound{g}\ {\isasymlbrace}\isaconst{True}{\isasymrbrace}{\isasymrbrakk}\ {\isasymLongrightarrow}\ \isaconst{rga{\isachardot}{\kern0pt}omv}\ \isavar{c}\ {\isasymlbrace}\isaconst{True}{\isasymrbrace}}%
}%
\SNIP{Hybrids-Paper-Statements:thm:omega-sound0+1-0}{%
\isakeywordONE{thm}\isamarkupfalse%
\ omega{\isacharunderscore}{\kern0pt}sound{\isadigit{0}}%
\isanewline%
}%
\SNIP{Hybrids-Paper-Statements:thm:omega-sound0+1-1}{%
\isa{{\isasymemptyset}\ {\isasymturnstile}\ \isavar{c}\ {\isasymLongrightarrow}\ \isaconst{rga{\isachardot}{\kern0pt}omv}\ \isavar{c}\ {\isasymlbrace}\isaconst{True}{\isasymrbrace}}%
}%
\SNIP{Hybrids-Paper-Statements:thm:ir-allE+9-0}{%
\isakeywordONE{thm}\isamarkupfalse%
\ ir{\isacharunderscore}{\kern0pt}allE%
\isanewline%
}%
\SNIP{Hybrids-Paper-Statements:thm:ir-allE+9-1}{%
\isa{{\isasymlbrakk}\isavar{{\isasymGamma}}\ {\isasymturnstile}\ \isactrlbold A\ \isactrlbold {\isasymcdot}\ \isavar{f}{\isacharsemicolon}{\kern0pt}\ \isavar{{\isasymGamma}}\ {\isasymturnstile}\ \isavar{a}\ \isactrlbold N{\isasymrbrakk}\ {\isasymLongrightarrow}\ \isavar{{\isasymGamma}}\ {\isasymturnstile}\ \isavar{f}\ \isactrlbold {\isasymcdot}\ \isavar{a}}%
}%
\SNIP{Hybrids-Paper-Statements:thm:ir-allI+9-0}{%
\isakeywordONE{thm}\isamarkupfalse%
\ ir{\isacharunderscore}{\kern0pt}allI%
\isanewline%
}%
\SNIP{Hybrids-Paper-Statements:thm:ir-allI+9-1}{%
\isa{\isactrlbold v\isactrlsub {\isadigit{0}}\ \isactrlbold N\ {\isasymtriangleright}\ {\isasymupharpoonleft}\isavar{{\isasymGamma}}\ {\isasymturnstile}\ {\isacharparenleft}{\kern0pt}{\isasymupharpoonleft}\isavar{f}{\isacharparenright}{\kern0pt}\ \isactrlbold {\isasymcdot}\ \isactrlbold v\isactrlsub {\isadigit{0}}\ {\isasymLongrightarrow}\ \isavar{{\isasymGamma}}\ {\isasymturnstile}\ \isactrlbold A\ \isactrlbold {\isasymcdot}\ \isavar{f}}%
}%
\SNIP{Hybrids-Paper-Statements:thm:ir-allI-open+6-0}{%
\isakeywordONE{thm}\isamarkupfalse%
\ ir{\isacharunderscore}{\kern0pt}allI{\isacharunderscore}{\kern0pt}open%
\isanewline%
}%
\SNIP{Hybrids-Paper-Statements:thm:ir-allI-open+6-1}{%
\isa{\isactrlbold v\isactrlsub {\isadigit{0}}\ \isactrlbold N\ {\isasymtriangleright}\ {\isasymupharpoonleft}\isavar{{\isasymGamma}}\ {\isasymturnstile}\ \isavar{c}\ {\isasymLongrightarrow}\ \isavar{{\isasymGamma}}\ {\isasymturnstile}\ \isactrlbold A\ \isactrlbold {\isasymcdot}\ {\isacharparenleft}{\kern0pt}\isactrlbold {\isasymlambda}\isavar{c}{\isacharparenright}{\kern0pt}}%
}%
\SNIP{Hybrids-Paper-Statements:thm:ir-allTI+4-0}{%
\isakeywordONE{thm}\isamarkupfalse%
\ ir{\isacharunderscore}{\kern0pt}allTI%
\isanewline%
}%
\SNIP{Hybrids-Paper-Statements:thm:ir-allTI+4-1}{%
\isa{\isavar{{\isasymGamma}}\ {\isasymturnstile}\ \isactrlbold A\ \isactrlbold {\isasymcdot}\ {\isacharparenleft}{\kern0pt}\isactrlbold {\isasymlambda}{\isacharparenleft}{\kern0pt}{\isacharparenleft}{\kern0pt}{\isasymupharpoonleft}\isavar{u}{\isacharparenright}{\kern0pt}\ \isactrlbold {\isasymcdot}\ \isactrlbold v\isactrlsub {\isadigit{0}}\ \isactrlbold B{\isacharparenright}{\kern0pt}{\isacharparenright}{\kern0pt}\ {\isasymLongrightarrow}\ \isavar{{\isasymGamma}}\ {\isasymturnstile}\ \isactrlbold A\ \isactrlbold {\isasymcdot}\ \isavar{u}\ \isactrlbold B}%
}%
\SNIP{Hybrids-Paper-Statements:thm:ir-allTI-open+3-0}{%
\isakeywordONE{thm}\isamarkupfalse%
\ ir{\isacharunderscore}{\kern0pt}allTI{\isacharunderscore}{\kern0pt}open%
\isanewline%
}%
\SNIP{Hybrids-Paper-Statements:thm:ir-allTI-open+3-1}{%
\isa{\isactrlbold v\isactrlsub {\isadigit{0}}\ \isactrlbold N\ {\isasymtriangleright}\ {\isasymupharpoonleft}\isavar{{\isasymGamma}}\ {\isasymturnstile}\ \isavar{c}\ \isactrlbold B\ {\isasymLongrightarrow}\ \isavar{{\isasymGamma}}\ {\isasymturnstile}\ \isactrlbold A\ \isactrlbold {\isasymcdot}\ {\isacharparenleft}{\kern0pt}\isactrlbold {\isasymlambda}\isavar{c}{\isacharparenright}{\kern0pt}\ \isactrlbold B}%
}%
\SNIP{Hybrids-Paper-Statements:thm:ir-boolI+5-0}{%
\isakeywordONE{thm}\isamarkupfalse%
\ ir{\isacharunderscore}{\kern0pt}boolI%
\isanewline%
}%
\SNIP{Hybrids-Paper-Statements:thm:ir-boolI+5-1}{%
\isa{\isavar{{\isasymGamma}}\ {\isasymturnstile}\ \isavar{a}\ \isactrlbold {\isasymor}\ \isactrlbold {\isasymnot}\isavar{a}\ {\isasymLongrightarrow}\ \isavar{{\isasymGamma}}\ {\isasymturnstile}\ \isavar{a}\ \isactrlbold B}%
}%
\SNIP{Hybrids-Paper-Statements:thm:ir-conv+6-0}{%
\isakeywordONE{thm}\isamarkupfalse%
\ ir{\isacharunderscore}{\kern0pt}conv%
\isanewline%
}%
\SNIP{Hybrids-Paper-Statements:thm:ir-conv+6-1}{%
\isa{{\isasymlbrakk}\isavar{{\isasymGamma}}\ {\isasymturnstile}\ \isavar{c{\isacharprime}{\kern0pt}}{\isacharsemicolon}{\kern0pt}\ \isaconst{hstep}\ \isavar{c}\ \isavar{c{\isacharprime}{\kern0pt}}{\isasymrbrakk}\ {\isasymLongrightarrow}\ \isavar{{\isasymGamma}}\ {\isasymturnstile}\ \isavar{c}}%
}%
\SNIP{Hybrids-Paper-Statements:thm:ir-convE+6-0}{%
\isakeywordONE{thm}\isamarkupfalse%
\ ir{\isacharunderscore}{\kern0pt}convE%
\isanewline%
}%
\SNIP{Hybrids-Paper-Statements:thm:ir-convE+6-1}{%
\isa{{\isasymlbrakk}\isavar{{\isasymGamma}}\ {\isasymturnstile}\ \isavar{c}{\isacharsemicolon}{\kern0pt}\ \isaconst{hstep}\ \isavar{c}\ \isavar{c{\isacharprime}{\kern0pt}}{\isasymrbrakk}\ {\isasymLongrightarrow}\ \isavar{{\isasymGamma}}\ {\isasymturnstile}\ \isavar{c{\isacharprime}{\kern0pt}}}%
}%
\SNIP{Hybrids-Paper-Statements:thm:ir-conv-neg+5-0}{%
\isakeywordONE{thm}\isamarkupfalse%
\ ir{\isacharunderscore}{\kern0pt}conv{\isacharunderscore}{\kern0pt}neg%
\isanewline%
}%
\SNIP{Hybrids-Paper-Statements:thm:ir-conv-neg+5-1}{%
\isa{{\isasymlbrakk}\isavar{{\isasymGamma}}\ {\isasymturnstile}\ \isactrlbold {\isasymnot}\isavar{c{\isacharprime}{\kern0pt}}{\isacharsemicolon}{\kern0pt}\ \isaconst{hstep}\ \isavar{c}\ \isavar{c{\isacharprime}{\kern0pt}}{\isasymrbrakk}\ {\isasymLongrightarrow}\ \isavar{{\isasymGamma}}\ {\isasymturnstile}\ \isactrlbold {\isasymnot}\isavar{c}}%
}%
\SNIP{Hybrids-Paper-Statements:thm:ir-conv-negE+5-0}{%
\isakeywordONE{thm}\isamarkupfalse%
\ ir{\isacharunderscore}{\kern0pt}conv{\isacharunderscore}{\kern0pt}negE%
\isanewline%
}%
\SNIP{Hybrids-Paper-Statements:thm:ir-conv-negE+5-1}{%
\isa{{\isasymlbrakk}\isavar{{\isasymGamma}}\ {\isasymturnstile}\ \isactrlbold {\isasymnot}\isavar{c}{\isacharsemicolon}{\kern0pt}\ \isaconst{hstep}\ \isavar{c}\ \isavar{c{\isacharprime}{\kern0pt}}{\isasymrbrakk}\ {\isasymLongrightarrow}\ \isavar{{\isasymGamma}}\ {\isasymturnstile}\ \isactrlbold {\isasymnot}\isavar{c{\isacharprime}{\kern0pt}}}%
}%
\SNIP{Hybrids-Paper-Statements:thm:ir-cut+7-0}{%
\isakeywordONE{thm}\isamarkupfalse%
\ ir{\isacharunderscore}{\kern0pt}cut%
\isanewline%
}%
\SNIP{Hybrids-Paper-Statements:thm:ir-cut+7-1}{%
\isa{{\isasymlbrakk}\isavar{{\isasymGamma}}\ {\isasymturnstile}\ \isavar{a}{\isacharsemicolon}{\kern0pt}\ \isavar{a}\ {\isasymtriangleright}\ \isavar{{\isasymGamma}}\ {\isasymturnstile}\ \isavar{c}{\isasymrbrakk}\ {\isasymLongrightarrow}\ \isavar{{\isasymGamma}}\ {\isasymturnstile}\ \isavar{c}}%
}%
\SNIP{Hybrids-Paper-Statements:thm:ir-disjE1+7-0}{%
\isakeywordONE{thm}\isamarkupfalse%
\ ir{\isacharunderscore}{\kern0pt}disjE{\isadigit{1}}%
\isanewline%
}%
\SNIP{Hybrids-Paper-Statements:thm:ir-disjE1+7-1}{%
\isa{{\isasymlbrakk}\isavar{{\isasymGamma}}\ {\isasymturnstile}\ \isavar{a}\ \isactrlbold {\isasymor}\ \isavar{b}{\isacharsemicolon}{\kern0pt}\ \isavar{a}\ {\isasymtriangleright}\ \isavar{{\isasymGamma}}\ {\isasymturnstile}\ \isavar{c}{\isacharsemicolon}{\kern0pt}\ \isavar{b}\ {\isasymtriangleright}\ \isavar{{\isasymGamma}}\ {\isasymturnstile}\ \isavar{c}{\isasymrbrakk}\ {\isasymLongrightarrow}\ \isavar{{\isasymGamma}}\ {\isasymturnstile}\ \isavar{c}}%
}%
\SNIP{Hybrids-Paper-Statements:thm:ir-disjE2+7-0}{%
\isakeywordONE{thm}\isamarkupfalse%
\ ir{\isacharunderscore}{\kern0pt}disjE{\isadigit{2}}%
\isanewline%
}%
\SNIP{Hybrids-Paper-Statements:thm:ir-disjE2+7-1}{%
\isa{\isavar{{\isasymGamma}}\ {\isasymturnstile}\ \isactrlbold {\isasymnot}{\isacharparenleft}{\kern0pt}\isavar{a}\ \isactrlbold {\isasymor}\ \isavar{b}{\isacharparenright}{\kern0pt}\ {\isasymLongrightarrow}\ \isavar{{\isasymGamma}}\ {\isasymturnstile}\ \isactrlbold {\isasymnot}\isavar{a}}%
}%
\SNIP{Hybrids-Paper-Statements:thm:ir-disjE3+7-0}{%
\isakeywordONE{thm}\isamarkupfalse%
\ ir{\isacharunderscore}{\kern0pt}disjE{\isadigit{3}}%
\isanewline%
}%
\SNIP{Hybrids-Paper-Statements:thm:ir-disjE3+7-1}{%
\isa{\isavar{{\isasymGamma}}\ {\isasymturnstile}\ \isactrlbold {\isasymnot}{\isacharparenleft}{\kern0pt}\isavar{a}\ \isactrlbold {\isasymor}\ \isavar{b}{\isacharparenright}{\kern0pt}\ {\isasymLongrightarrow}\ \isavar{{\isasymGamma}}\ {\isasymturnstile}\ \isactrlbold {\isasymnot}\isavar{b}}%
}%
\SNIP{Hybrids-Paper-Statements:thm:ir-disjI1+8-0}{%
\isakeywordONE{thm}\isamarkupfalse%
\ ir{\isacharunderscore}{\kern0pt}disjI{\isadigit{1}}%
\isanewline%
}%
\SNIP{Hybrids-Paper-Statements:thm:ir-disjI1+8-1}{%
\isa{{\isasymlbrakk}\isavar{{\isasymGamma}}\ {\isasymturnstile}\ \isavar{a}{\isacharsemicolon}{\kern0pt}\ \isaconst{wft}\ \isavar{b}{\isasymrbrakk}\ {\isasymLongrightarrow}\ \isavar{{\isasymGamma}}\ {\isasymturnstile}\ \isavar{a}\ \isactrlbold {\isasymor}\ \isavar{b}}%
}%
\SNIP{Hybrids-Paper-Statements:thm:ir-disjI2+8-0}{%
\isakeywordONE{thm}\isamarkupfalse%
\ ir{\isacharunderscore}{\kern0pt}disjI{\isadigit{2}}%
\isanewline%
}%
\SNIP{Hybrids-Paper-Statements:thm:ir-disjI2+8-1}{%
\isa{{\isasymlbrakk}\isavar{{\isasymGamma}}\ {\isasymturnstile}\ \isavar{b}{\isacharsemicolon}{\kern0pt}\ \isaconst{wft}\ \isavar{a}{\isasymrbrakk}\ {\isasymLongrightarrow}\ \isavar{{\isasymGamma}}\ {\isasymturnstile}\ \isavar{a}\ \isactrlbold {\isasymor}\ \isavar{b}}%
}%
\SNIP{Hybrids-Paper-Statements:thm:ir-disjI3+7-0}{%
\isakeywordONE{thm}\isamarkupfalse%
\ ir{\isacharunderscore}{\kern0pt}disjI{\isadigit{3}}%
\isanewline%
}%
\SNIP{Hybrids-Paper-Statements:thm:ir-disjI3+7-1}{%
\isa{{\isasymlbrakk}\isavar{{\isasymGamma}}\ {\isasymturnstile}\ \isactrlbold {\isasymnot}\isavar{a}{\isacharsemicolon}{\kern0pt}\ \isavar{{\isasymGamma}}\ {\isasymturnstile}\ \isactrlbold {\isasymnot}\isavar{b}{\isasymrbrakk}\ {\isasymLongrightarrow}\ \isavar{{\isasymGamma}}\ {\isasymturnstile}\ \isactrlbold {\isasymnot}{\isacharparenleft}{\kern0pt}\isavar{a}\ \isactrlbold {\isasymor}\ \isavar{b}{\isacharparenright}{\kern0pt}}%
}%
\SNIP{Hybrids-Paper-Statements:thm:ir-dnegE+7-0}{%
\isakeywordONE{thm}\isamarkupfalse%
\ ir{\isacharunderscore}{\kern0pt}dnegE%
\isanewline%
}%
\SNIP{Hybrids-Paper-Statements:thm:ir-dnegE+7-1}{%
\isa{\isavar{{\isasymGamma}}\ {\isasymturnstile}\ \isactrlbold {\isasymnot}\isactrlbold {\isasymnot}\isavar{a}\ {\isasymLongrightarrow}\ \isavar{{\isasymGamma}}\ {\isasymturnstile}\ \isavar{a}}%
}%
\SNIP{Hybrids-Paper-Statements:thm:ir-dnegI+7-0}{%
\isakeywordONE{thm}\isamarkupfalse%
\ ir{\isacharunderscore}{\kern0pt}dnegI%
\isanewline%
}%
\SNIP{Hybrids-Paper-Statements:thm:ir-dnegI+7-1}{%
\isa{\isavar{{\isasymGamma}}\ {\isasymturnstile}\ \isavar{a}\ {\isasymLongrightarrow}\ \isavar{{\isasymGamma}}\ {\isasymturnstile}\ \isactrlbold {\isasymnot}\isactrlbold {\isasymnot}\isavar{a}}%
}%
\SNIP{Hybrids-Paper-Statements:thm:ir-eqTI+6-0}{%
\isakeywordONE{thm}\isamarkupfalse%
\ ir{\isacharunderscore}{\kern0pt}eqTI%
\isanewline%
}%
\SNIP{Hybrids-Paper-Statements:thm:ir-eqTI+6-1}{%
\isa{{\isasymlbrakk}\isavar{{\isasymGamma}}\ {\isasymturnstile}\ \isavar{a}\ \isactrlbold N{\isacharsemicolon}{\kern0pt}\ \isavar{{\isasymGamma}}\ {\isasymturnstile}\ \isavar{b}\ \isactrlbold N{\isasymrbrakk}\ {\isasymLongrightarrow}\ \isavar{{\isasymGamma}}\ {\isasymturnstile}\ \isavar{a}\ \isactrlbold {\isacharequal}{\kern0pt}\ \isavar{b}\ \isactrlbold B}%
}%
\SNIP{Hybrids-Paper-Statements:thm:ir-hyp+7-0}{%
\isakeywordONE{thm}\isamarkupfalse%
\ ir{\isacharunderscore}{\kern0pt}hyp%
\isanewline%
}%
\SNIP{Hybrids-Paper-Statements:thm:ir-hyp+7-1}{%
\isa{\isaconst{wft}\ \isavar{c}\ {\isasymLongrightarrow}\ \isavar{c}\ {\isasymtriangleright}\ \isavar{{\isasymGamma}}\ {\isasymturnstile}\ \isavar{c}}%
}%
\SNIP{Hybrids-Paper-Statements:thm:ir-impI-bool+5-0}{%
\isakeywordONE{thm}\isamarkupfalse%
\ ir{\isacharunderscore}{\kern0pt}impI{\isacharunderscore}{\kern0pt}bool%
\isanewline%
}%
\SNIP{Hybrids-Paper-Statements:thm:ir-impI-bool+5-1}{%
\isa{{\isasymlbrakk}\isavar{{\isasymGamma}}\ {\isasymturnstile}\ \isavar{a}\ \isactrlbold B{\isacharsemicolon}{\kern0pt}\ \isavar{a}\ {\isasymtriangleright}\ \isavar{{\isasymGamma}}\ {\isasymturnstile}\ \isavar{c}{\isasymrbrakk}\ {\isasymLongrightarrow}\ \isavar{{\isasymGamma}}\ {\isasymturnstile}\ \isavar{a}\ \isactrlbold {\isasymlongrightarrow}\ \isavar{c}}%
}%
\SNIP{Hybrids-Paper-Statements:thm:ir-impTI+6-0}{%
\isakeywordONE{thm}\isamarkupfalse%
\ ir{\isacharunderscore}{\kern0pt}impTI%
\isanewline%
}%
\SNIP{Hybrids-Paper-Statements:thm:ir-impTI+6-1}{%
\isa{{\isasymlbrakk}\isavar{{\isasymGamma}}\ {\isasymturnstile}\ \isavar{a}\ \isactrlbold B{\isacharsemicolon}{\kern0pt}\ \isavar{{\isasymGamma}}\ {\isasymturnstile}\ \isavar{b}\ \isactrlbold B{\isasymrbrakk}\ {\isasymLongrightarrow}\ \isavar{{\isasymGamma}}\ {\isasymturnstile}\ \isavar{a}\ \isactrlbold {\isasymlongrightarrow}\ \isavar{b}\ \isactrlbold B}%
}%
\SNIP{Hybrids-Paper-Statements:thm:ir-mp+5-0}{%
\isakeywordONE{thm}\isamarkupfalse%
\ ir{\isacharunderscore}{\kern0pt}mp%
\isanewline%
}%
\SNIP{Hybrids-Paper-Statements:thm:ir-mp+5-1}{%
\isa{{\isasymlbrakk}\isavar{{\isasymGamma}}\ {\isasymturnstile}\ \isavar{a}\ \isactrlbold {\isasymlongrightarrow}\ \isavar{b}{\isacharsemicolon}{\kern0pt}\ \isavar{{\isasymGamma}}\ {\isasymturnstile}\ \isavar{a}{\isasymrbrakk}\ {\isasymLongrightarrow}\ \isavar{{\isasymGamma}}\ {\isasymturnstile}\ \isavar{b}}%
}%
\SNIP{Hybrids-Paper-Statements:thm:ir-negE+8-0}{%
\isakeywordONE{thm}\isamarkupfalse%
\ ir{\isacharunderscore}{\kern0pt}negE%
\isanewline%
}%
\SNIP{Hybrids-Paper-Statements:thm:ir-negE+8-1}{%
\isa{{\isasymlbrakk}\isavar{{\isasymGamma}}\ {\isasymturnstile}\ \isactrlbold {\isasymnot}\isavar{a}{\isacharsemicolon}{\kern0pt}\ \isavar{{\isasymGamma}}\ {\isasymturnstile}\ \isavar{a}{\isacharsemicolon}{\kern0pt}\ \isaconst{wft}\ \isavar{c}{\isasymrbrakk}\ {\isasymLongrightarrow}\ \isavar{{\isasymGamma}}\ {\isasymturnstile}\ \isavar{c}}%
}%
\SNIP{Hybrids-Paper-Statements:thm:ir-negTI+6-0}{%
\isakeywordONE{thm}\isamarkupfalse%
\ ir{\isacharunderscore}{\kern0pt}negTI%
\isanewline%
}%
\SNIP{Hybrids-Paper-Statements:thm:ir-negTI+6-1}{%
\isa{\isavar{{\isasymGamma}}\ {\isasymturnstile}\ \isavar{a}\ \isactrlbold B\ {\isasymLongrightarrow}\ \isavar{{\isasymGamma}}\ {\isasymturnstile}\ \isactrlbold {\isasymnot}\isavar{a}\ \isactrlbold B}%
}%
\SNIP{Hybrids-Paper-Statements:thm:ir-not-allE+6-0}{%
\isakeywordONE{thm}\isamarkupfalse%
\ ir{\isacharunderscore}{\kern0pt}not{\isacharunderscore}{\kern0pt}allE%
\isanewline%
}%
\SNIP{Hybrids-Paper-Statements:thm:ir-not-allE+6-1}{%
\isa{{\isasymlbrakk}\isavar{{\isasymGamma}}\ {\isasymturnstile}\ \isactrlbold {\isasymnot}\isactrlbold A\ \isactrlbold {\isasymcdot}\ \isavar{f}{\isacharsemicolon}{\kern0pt}\ \isactrlbold v\isactrlsub {\isadigit{0}}\ \isactrlbold N\ {\isasymtriangleright}\ \isactrlbold {\isasymnot}{\isacharparenleft}{\kern0pt}{\isasymupharpoonleft}\isavar{f}{\isacharparenright}{\kern0pt}\ \isactrlbold {\isasymcdot}\ \isactrlbold v\isactrlsub {\isadigit{0}}\ {\isasymtriangleright}\ {\isasymupharpoonleft}\isavar{{\isasymGamma}}\ {\isasymturnstile}\ {\isasymupharpoonleft}\isavar{c}{\isasymrbrakk}\ {\isasymLongrightarrow}\ \isavar{{\isasymGamma}}\ {\isasymturnstile}\ \isavar{c}}%
}%
\SNIP{Hybrids-Paper-Statements:thm:ir-not-allI+6-0}{%
\isakeywordONE{thm}\isamarkupfalse%
\ ir{\isacharunderscore}{\kern0pt}not{\isacharunderscore}{\kern0pt}allI%
\isanewline%
}%
\SNIP{Hybrids-Paper-Statements:thm:ir-not-allI+6-1}{%
\isa{{\isasymlbrakk}\isavar{{\isasymGamma}}\ {\isasymturnstile}\ \isactrlbold {\isasymnot}\isavar{f}\ \isactrlbold {\isasymcdot}\ \isavar{a}{\isacharsemicolon}{\kern0pt}\ \isavar{{\isasymGamma}}\ {\isasymturnstile}\ \isavar{a}\ \isactrlbold N{\isasymrbrakk}\ {\isasymLongrightarrow}\ \isavar{{\isasymGamma}}\ {\isasymturnstile}\ \isactrlbold {\isasymnot}\isactrlbold A\ \isactrlbold {\isasymcdot}\ \isavar{f}}%
}%
\SNIP{Hybrids-Paper-Statements:thm:ir-orTI+5-0}{%
\isakeywordONE{thm}\isamarkupfalse%
\ ir{\isacharunderscore}{\kern0pt}orTI%
\isanewline%
}%
\SNIP{Hybrids-Paper-Statements:thm:ir-orTI+5-1}{%
\isa{{\isasymlbrakk}\isavar{{\isasymGamma}}\ {\isasymturnstile}\ \isavar{a}\ \isactrlbold B{\isacharsemicolon}{\kern0pt}\ \isavar{{\isasymGamma}}\ {\isasymturnstile}\ \isavar{b}\ \isactrlbold B{\isasymrbrakk}\ {\isasymLongrightarrow}\ \isavar{{\isasymGamma}}\ {\isasymturnstile}\ \isavar{a}\ \isactrlbold {\isasymor}\ \isavar{b}\ \isactrlbold B}%
}%
\SNIP{Hybrids-Paper-Statements:thm:ir-sub1+7-0}{%
\isakeywordONE{thm}\isamarkupfalse%
\ ir{\isacharunderscore}{\kern0pt}sub{\isadigit{1}}%
\isanewline%
}%
\SNIP{Hybrids-Paper-Statements:thm:ir-sub1+7-1}{%
\isa{{\isasymlbrakk}\isavar{{\isasymGamma}}\ {\isasymturnstile}\ \isavar{c}{\isacharsemicolon}{\kern0pt}\ \isaconst{wfc}\ \isavar{{\isasymGamma}}{\isacharsemicolon}{\kern0pt}\ \isaconst{wft}\ \isavar{s}{\isasymrbrakk}\ {\isasymLongrightarrow}\ {\isacharbrackleft}{\kern0pt}\isavar{v}{\isasymZpinj}\isavar{s}{\isacharbrackright}{\kern0pt}\isavar{{\isasymGamma}}\ {\isasymturnstile}\ {\isacharbrackleft}{\kern0pt}\isavar{v}{\isasymZpinj}\isavar{s}{\isacharbrackright}{\kern0pt}\isavar{c}}%
}%
\SNIP{Hybrids-Paper-Statements:thm:ir-subf+7-0}{%
\isakeywordONE{thm}\isamarkupfalse%
\ ir{\isacharunderscore}{\kern0pt}subf%
\isanewline%
}%
\SNIP{Hybrids-Paper-Statements:thm:ir-subf+7-1}{%
\isa{{\isasymlbrakk}\isavar{{\isasymGamma}}\ {\isasymturnstile}\ \isavar{c}{\isacharsemicolon}{\kern0pt}\ \isaconst{wfc}\ \isavar{{\isasymGamma}}{\isacharsemicolon}{\kern0pt}\ {\isasymAnd}\isabound{v}{\isachardot}{\kern0pt}\ \isaconst{wft}\ {\isacharparenleft}{\kern0pt}\isavar{{\isasymsigma}}\ \isabound{v}{\isacharparenright}{\kern0pt}{\isasymrbrakk}\ {\isasymLongrightarrow}\ {\isacharparenleft}{\kern0pt}{\isasymdownharpoonleft}{\isacharparenright}{\kern0pt}\ \isavar{{\isasymsigma}}\ {\isacharbar}{\kern0pt}{\isacharbackquote}{\kern0pt}{\isacharbar}{\kern0pt}\ \isavar{{\isasymGamma}}\ {\isasymturnstile}\ \isavar{{\isasymsigma}}\ {\isasymdownharpoonleft}\ \isavar{c}}%
}%
\SNIP{Hybrids-Paper-Statements:thm:ir-suc-ne0+9-0}{%
\isakeywordONE{thm}\isamarkupfalse%
\ ir{\isacharunderscore}{\kern0pt}suc{\isacharunderscore}{\kern0pt}ne{\isadigit{0}}%
\isanewline%
}%
\SNIP{Hybrids-Paper-Statements:thm:ir-suc-ne0+9-1}{%
\isa{\isavar{{\isasymGamma}}\ {\isasymturnstile}\ \isavar{a}\ \isactrlbold N\ {\isasymLongrightarrow}\ \isavar{{\isasymGamma}}\ {\isasymturnstile}\ \isactrlbold S\ \isavar{a}\ \isactrlbold {\isasymnoteq}\ \isactrlbold {\isadigit{0}}}%
}%
\SNIP{Hybrids-Paper-Statements:thm:ir-weaken-sub+5-0}{%
\isakeywordONE{thm}\isamarkupfalse%
\ ir{\isacharunderscore}{\kern0pt}weaken{\isacharunderscore}{\kern0pt}sub%
\isanewline%
}%
\SNIP{Hybrids-Paper-Statements:thm:ir-weaken-sub+5-1}{%
\isa{{\isasymlbrakk}\isavar{{\isasymGamma}}\ {\isasymturnstile}\ \isavar{c}{\isacharsemicolon}{\kern0pt}\ \isavar{{\isasymGamma}}\ {\isacharbar}{\kern0pt}{\isasymsubseteq}{\isacharbar}{\kern0pt}\ \isavar{{\isasymDelta}}{\isasymrbrakk}\ {\isasymLongrightarrow}\ \isavar{{\isasymDelta}}\ {\isasymturnstile}\ \isavar{c}}%
}%
\SNIP{Hybrids-Paper-Statements:thm:n2pr-derives+5-0}{%
\isakeywordONE{thm}\isamarkupfalse%
\ n{\isadigit{2}}pr{\isacharunderscore}{\kern0pt}derives%
\isanewline%
}%
\SNIP{Hybrids-Paper-Statements:thm:n2pr-derives+5-1}{%
\isa{\isaconst{n{\isadigit{2}}pr}\ {\isacharparenleft}{\kern0pt}{\isasymlambda}\isabound{x}\ \isabound{y}{\isachardot}{\kern0pt}\ {\isasymlbrace}\isaconst{try{\isacharunderscore}{\kern0pt}rule}\ \isaconst{derives}\ \isabound{x}\ \isabound{y}{\isasymrbrace}{\isacharparenright}{\kern0pt}}%
}%
\SNIP{Hybrids-Paper-Statements:context:sri-tab+2-0}{%
\isakeywordONE{context}\isamarkupfalse%
\ sri{\isacharunderscore}{\kern0pt}tab%
}%
\SNIP{Hybrids-Paper-Statements:thm:rkhf-rkof+1-0}{%
\isakeywordONE{thm}\isamarkupfalse%
\ rkhf{\isacharunderscore}{\kern0pt}rkof{\isachardot}{\kern0pt}intros%
\isanewline%
}%
\SNIP{Hybrids-Paper-Statements:thm:rkhf-rkof+1-1}{%
\isa{\isaconst{sri{\isacharunderscore}{\kern0pt}tab}\ \isavar{slt}\ \isavar{sR}\ \isavar{E}\ \isavar{ar}\ \isavar{lv}\ \isavar{ante}\ {\isasymLongrightarrow}\ \isaconst{sri{\isacharunderscore}{\kern0pt}tab{\isachardot}{\kern0pt}rkhf}\ \isavar{E}\ \isavar{ar}\ \isavar{ante}\ \isavar{Pr}\ {\isacharparenleft}{\kern0pt}\isaconst{Suc}\ \isavar{s}{\isacharparenright}{\kern0pt}\ {\isacharparenleft}{\kern0pt}\isactrlbold {\isasymlambda}\isavar{b}{\isacharparenright}{\kern0pt}\ {\isacharparenleft}{\kern0pt}\isaconst{rkhR}\ {\isacharparenleft}{\kern0pt}\isaconst{rhLam}\ \isavar{b}{\isacharparenright}{\kern0pt}{\isacharparenright}{\kern0pt}\isasep\isanewline%
}%
\SNIP{Hybrids-Paper-Statements:thm:rkhf-rkof+1-2}{%
\isaconst{sri{\isacharunderscore}{\kern0pt}tab}\ \isavar{slt}\ \isavar{sR}\ \isavar{E}\ \isavar{ar}\ \isavar{lv}\ \isavar{ante}\ {\isasymLongrightarrow}\ \isaconst{sri{\isacharunderscore}{\kern0pt}tab{\isachardot}{\kern0pt}rkhf}\ \isavar{E}\ \isavar{ar}\ \isavar{ante}\ \isavar{Pr}\ {\isacharparenleft}{\kern0pt}\isaconst{Suc}\ \isavar{s}{\isacharparenright}{\kern0pt}\ \isactrlbold R\ {\isacharparenleft}{\kern0pt}\isaconst{rkhR}\ \isaconst{rhR{\isadigit{0}}}{\isacharparenright}{\kern0pt}\isasep\isanewline%
}%
\SNIP{Hybrids-Paper-Statements:thm:rkhf-rkof+1-3}{%
\isaconst{sri{\isacharunderscore}{\kern0pt}tab}\ \isavar{slt}\ \isavar{sR}\ \isavar{E}\ \isavar{ar}\ \isavar{lv}\ \isavar{ante}\ {\isasymLongrightarrow}\ \isaconst{sri{\isacharunderscore}{\kern0pt}tab{\isachardot}{\kern0pt}rkhf}\ \isavar{E}\ \isavar{ar}\ \isavar{ante}\ \isavar{Pr}\ {\isacharparenleft}{\kern0pt}\isaconst{Suc}\ \isavar{s}{\isacharparenright}{\kern0pt}\ \isactrlbold A\ {\isacharparenleft}{\kern0pt}\isaconst{rkhR}\ \isaconst{rhA}{\isacharparenright}{\kern0pt}\isasep\isanewline%
}%
\SNIP{Hybrids-Paper-Statements:thm:rkhf-rkof+1-4}{%
{\isasymlbrakk}\isaconst{sri{\isacharunderscore}{\kern0pt}tab}\ \isavar{slt}\ \isavar{sR}\ \isavar{E}\ \isavar{ar}\ \isavar{lv}\ \isavar{ante}{\isacharsemicolon}{\kern0pt}\ \isaconst{sri{\isacharunderscore}{\kern0pt}tab{\isachardot}{\kern0pt}rkhf}\ \isavar{E}\ \isavar{ar}\ \isavar{ante}\ \isavar{Pr}\ \isavar{s}\ \isavar{t}\ {\isacharparenleft}{\kern0pt}\isaconst{rkhR}\ \isaconst{rhR{\isadigit{0}}}{\isacharparenright}{\kern0pt}{\isasymrbrakk}\ {\isasymLongrightarrow}\ \isaconst{sri{\isacharunderscore}{\kern0pt}tab{\isachardot}{\kern0pt}rkhf}\ \isavar{E}\ \isavar{ar}\ \isavar{ante}\ \isavar{Pr}\ {\isacharparenleft}{\kern0pt}\isaconst{Suc}\ \isavar{s}{\isacharparenright}{\kern0pt}\ {\isacharparenleft}{\kern0pt}\isavar{t}\ \isactrlbold {\isasymcdot}\ \isavar{g}{\isacharparenright}{\kern0pt}\ {\isacharparenleft}{\kern0pt}\isaconst{rkhR}\ {\isacharparenleft}{\kern0pt}\isaconst{rhR{\isadigit{1}}}\ \isavar{g}{\isacharparenright}{\kern0pt}{\isacharparenright}{\kern0pt}\isasep\isanewline%
}%
\SNIP{Hybrids-Paper-Statements:thm:rkhf-rkof+1-5}{%
{\isasymlbrakk}\isaconst{sri{\isacharunderscore}{\kern0pt}tab}\ \isavar{slt}\ \isavar{sR}\ \isavar{E}\ \isavar{ar}\ \isavar{lv}\ \isavar{ante}{\isacharsemicolon}{\kern0pt}\ \isaconst{sri{\isacharunderscore}{\kern0pt}tab{\isachardot}{\kern0pt}rkhf}\ \isavar{E}\ \isavar{ar}\ \isavar{ante}\ \isavar{Pr}\ \isavar{s}\ \isavar{t}\ {\isacharparenleft}{\kern0pt}\isaconst{rkhR}\ {\isacharparenleft}{\kern0pt}\isaconst{rhR{\isadigit{1}}}\ \isavar{g}{\isacharparenright}{\kern0pt}{\isacharparenright}{\kern0pt}{\isasymrbrakk}\ {\isasymLongrightarrow}\ \isaconst{sri{\isacharunderscore}{\kern0pt}tab{\isachardot}{\kern0pt}rkhf}\ \isavar{E}\ \isavar{ar}\ \isavar{ante}\ \isavar{Pr}\ {\isacharparenleft}{\kern0pt}\isaconst{Suc}\ \isavar{s}{\isacharparenright}{\kern0pt}\ {\isacharparenleft}{\kern0pt}\isavar{t}\ \isactrlbold {\isasymcdot}\ \isavar{h}{\isacharparenright}{\kern0pt}\ {\isacharparenleft}{\kern0pt}\isaconst{rkhR}\ {\isacharparenleft}{\kern0pt}\isaconst{rhR{\isadigit{2}}}\ \isavar{g}\ \isavar{h}{\isacharparenright}{\kern0pt}{\isacharparenright}{\kern0pt}\isasep\isanewline%
}%
\SNIP{Hybrids-Paper-Statements:thm:rkhf-rkof+1-6}{%
{\isasymlbrakk}\isaconst{sri{\isacharunderscore}{\kern0pt}tab}\ \isavar{slt}\ \isavar{sR}\ \isavar{E}\ \isavar{ar}\ \isavar{lv}\ \isavar{ante}{\isacharsemicolon}{\kern0pt}\ \isaconst{sri{\isacharunderscore}{\kern0pt}tab{\isachardot}{\kern0pt}rkhf}\ \isavar{E}\ \isavar{ar}\ \isavar{ante}\ \isavar{Pr}\ \isavar{s}\ \isavar{t}\ {\isacharparenleft}{\kern0pt}\isaconst{rkhR}\ {\isacharparenleft}{\kern0pt}\isaconst{rhLam}\ \isavar{b}{\isacharparenright}{\kern0pt}{\isacharparenright}{\kern0pt}{\isacharsemicolon}{\kern0pt}\ \isaconst{sri{\isacharunderscore}{\kern0pt}tab{\isachardot}{\kern0pt}rkhf}\ \isavar{E}\ \isavar{ar}\ \isavar{ante}\ \isavar{Pr}\ \isavar{s}\ {\isacharparenleft}{\kern0pt}\isaconst{bsub}\ \isavar{u}\ \isavar{b}{\isacharparenright}{\kern0pt}\ \isavar{w}{\isasymrbrakk}\ {\isasymLongrightarrow}\ \isaconst{sri{\isacharunderscore}{\kern0pt}tab{\isachardot}{\kern0pt}rkhf}\ \isavar{E}\ \isavar{ar}\ \isavar{ante}\ \isavar{Pr}\ {\isacharparenleft}{\kern0pt}\isaconst{Suc}\ \isavar{s}{\isacharparenright}{\kern0pt}\ {\isacharparenleft}{\kern0pt}\isavar{t}\ \isactrlbold {\isasymcdot}\ \isavar{u}{\isacharparenright}{\kern0pt}\ \isavar{w}\isasep\isanewline%
}%
\SNIP{Hybrids-Paper-Statements:thm:rkhf-rkof+1-7}{%
{\isasymlbrakk}\isaconst{sri{\isacharunderscore}{\kern0pt}tab}\ \isavar{slt}\ \isavar{sR}\ \isavar{E}\ \isavar{ar}\ \isavar{lv}\ \isavar{ante}{\isacharsemicolon}{\kern0pt}\ \isaconst{sri{\isacharunderscore}{\kern0pt}tab{\isachardot}{\kern0pt}rkhf}\ \isavar{E}\ \isavar{ar}\ \isavar{ante}\ \isavar{Pr}\ \isavar{s}\ \isavar{t}\ {\isacharparenleft}{\kern0pt}\isaconst{rkhR}\ {\isacharparenleft}{\kern0pt}\isaconst{rhR{\isadigit{2}}}\ \isavar{g}\ \isavar{h}{\isacharparenright}{\kern0pt}{\isacharparenright}{\kern0pt}{\isacharsemicolon}{\kern0pt}\ \isaconst{sri{\isacharunderscore}{\kern0pt}tab{\isachardot}{\kern0pt}rkof}\ \isavar{E}\ \isavar{ar}\ \isavar{ante}\ \isavar{Pr}\ \isavar{s}\ \isavar{m}\ {\isadigit{0}}{\isacharsemicolon}{\kern0pt}\ \isaconst{sri{\isacharunderscore}{\kern0pt}tab{\isachardot}{\kern0pt}rkhf}\ \isavar{E}\ \isavar{ar}\ \isavar{ante}\ \isavar{Pr}\ \isavar{s}\ \isavar{g}\ \isavar{w}{\isasymrbrakk}\ {\isasymLongrightarrow}\ \isaconst{sri{\isacharunderscore}{\kern0pt}tab{\isachardot}{\kern0pt}rkhf}\ \isavar{E}\ \isavar{ar}\ \isavar{ante}\ \isavar{Pr}\ {\isacharparenleft}{\kern0pt}\isaconst{Suc}\ \isavar{s}{\isacharparenright}{\kern0pt}\ {\isacharparenleft}{\kern0pt}\isavar{t}\ \isactrlbold {\isasymcdot}\ \isavar{m}{\isacharparenright}{\kern0pt}\ \isavar{w}\isasep\isanewline%
}%
\SNIP{Hybrids-Paper-Statements:thm:rkhf-rkof+1-8}{%
{\isasymlbrakk}\isaconst{sri{\isacharunderscore}{\kern0pt}tab}\ \isavar{slt}\ \isavar{sR}\ \isavar{E}\ \isavar{ar}\ \isavar{lv}\ \isavar{ante}{\isacharsemicolon}{\kern0pt}\ \isaconst{sri{\isacharunderscore}{\kern0pt}tab{\isachardot}{\kern0pt}rkhf}\ \isavar{E}\ \isavar{ar}\ \isavar{ante}\ \isavar{Pr}\ \isavar{s}\ \isavar{t}\ {\isacharparenleft}{\kern0pt}\isaconst{rkhR}\ {\isacharparenleft}{\kern0pt}\isaconst{rhR{\isadigit{2}}}\ \isavar{g}\ \isavar{h}{\isacharparenright}{\kern0pt}{\isacharparenright}{\kern0pt}{\isacharsemicolon}{\kern0pt}\ \isaconst{sri{\isacharunderscore}{\kern0pt}tab{\isachardot}{\kern0pt}rkof}\ \isavar{E}\ \isavar{ar}\ \isavar{ante}\ \isavar{Pr}\ \isavar{s}\ \isavar{m}\ {\isacharparenleft}{\kern0pt}\isaconst{Suc}\ \isavar{k}{\isacharparenright}{\kern0pt}{\isacharsemicolon}{\kern0pt}\ \isaconst{sri{\isacharunderscore}{\kern0pt}tab{\isachardot}{\kern0pt}rkhf}\ \isavar{E}\ \isavar{ar}\ \isavar{ante}\ \isavar{Pr}\ \isavar{s}\ {\isacharparenleft}{\kern0pt}\isavar{h}\ \isactrlbold {\isasymcdot}\ {\isacharparenleft}{\kern0pt}\isactrlbold n\isavar{k}{\isacharparenright}{\kern0pt}\ \isactrlbold {\isasymcdot}\ {\isacharparenleft}{\kern0pt}\isactrlbold R\ \isactrlbold {\isasymcdot}\ \isavar{g}\ \isactrlbold {\isasymcdot}\ \isavar{h}\ \isactrlbold {\isasymcdot}\ {\isacharparenleft}{\kern0pt}\isactrlbold n\isavar{k}{\isacharparenright}{\kern0pt}{\isacharparenright}{\kern0pt}{\isacharparenright}{\kern0pt}\ \isavar{w}{\isasymrbrakk}\ {\isasymLongrightarrow}\ \isaconst{sri{\isacharunderscore}{\kern0pt}tab{\isachardot}{\kern0pt}rkhf}\ \isavar{E}\ \isavar{ar}\ \isavar{ante}\ \isavar{Pr}\ {\isacharparenleft}{\kern0pt}\isaconst{Suc}\ \isavar{s}{\isacharparenright}{\kern0pt}\ {\isacharparenleft}{\kern0pt}\isavar{t}\ \isactrlbold {\isasymcdot}\ \isavar{m}{\isacharparenright}{\kern0pt}\ \isavar{w}\isasep\isanewline%
}%
\SNIP{Hybrids-Paper-Statements:thm:rkhf-rkof+1-9}{%
{\isasymlbrakk}\isaconst{sri{\isacharunderscore}{\kern0pt}tab}\ \isavar{slt}\ \isavar{sR}\ \isavar{E}\ \isavar{ar}\ \isavar{lv}\ \isavar{ante}{\isacharsemicolon}{\kern0pt}\ \isavar{k}\ {\isasymin}\ \isavar{E}{\isasymrbrakk}\ {\isasymLongrightarrow}\ \isaconst{sri{\isacharunderscore}{\kern0pt}tab{\isachardot}{\kern0pt}rkhf}\ \isavar{E}\ \isavar{ar}\ \isavar{ante}\ \isavar{Pr}\ {\isacharparenleft}{\kern0pt}\isaconst{Suc}\ \isavar{s}{\isacharparenright}{\kern0pt}\ {\isacharparenleft}{\kern0pt}\isaconst{sri{\isacharunderscore}{\kern0pt}c}\ \isavar{k}{\isacharparenright}{\kern0pt}\ {\isacharparenleft}{\kern0pt}\isaconst{rkhI}\ \isavar{k}\ {\isacharbrackleft}{\kern0pt}{\isacharbrackright}{\kern0pt}{\isacharparenright}{\kern0pt}\isasep\isanewline%
}%
\SNIP{Hybrids-Paper-Statements:thm:rkhf-rkof+1-10}{%
{\isasymlbrakk}\isaconst{sri{\isacharunderscore}{\kern0pt}tab}\ \isavar{slt}\ \isavar{sR}\ \isavar{E}\ \isavar{ar}\ \isavar{lv}\ \isavar{ante}{\isacharsemicolon}{\kern0pt}\ \isaconst{sri{\isacharunderscore}{\kern0pt}tab{\isachardot}{\kern0pt}rkhf}\ \isavar{E}\ \isavar{ar}\ \isavar{ante}\ \isavar{Pr}\ \isavar{s}\ \isavar{t}\ {\isacharparenleft}{\kern0pt}\isaconst{rkhI}\ \isavar{k}\ \isavar{ts}{\isacharparenright}{\kern0pt}{\isacharsemicolon}{\kern0pt}\ \isaconst{length}\ \isavar{ts}\ {\isacharless}{\kern0pt}\ \isavar{ar}\ \isavar{k}{\isasymrbrakk}\ {\isasymLongrightarrow}\ \isaconst{sri{\isacharunderscore}{\kern0pt}tab{\isachardot}{\kern0pt}rkhf}\ \isavar{E}\ \isavar{ar}\ \isavar{ante}\ \isavar{Pr}\ {\isacharparenleft}{\kern0pt}\isaconst{Suc}\ \isavar{s}{\isacharparenright}{\kern0pt}\ {\isacharparenleft}{\kern0pt}\isavar{t}\ \isactrlbold {\isasymcdot}\ \isavar{u}{\isacharparenright}{\kern0pt}\ {\isacharparenleft}{\kern0pt}\isaconst{rkhI}\ \isavar{k}\ {\isacharparenleft}{\kern0pt}\isavar{ts}\ {\isacharat}{\kern0pt}\ {\isacharbrackleft}{\kern0pt}\isavar{u}{\isacharbrackright}{\kern0pt}{\isacharparenright}{\kern0pt}{\isacharparenright}{\kern0pt}\isasep\isanewline%
}%
\SNIP{Hybrids-Paper-Statements:thm:rkhf-rkof+1-11}{%
\isaconst{sri{\isacharunderscore}{\kern0pt}tab}\ \isavar{slt}\ \isavar{sR}\ \isavar{E}\ \isavar{ar}\ \isavar{lv}\ \isavar{ante}\ {\isasymLongrightarrow}\ \isaconst{sri{\isacharunderscore}{\kern0pt}tab{\isachardot}{\kern0pt}rkof}\ \isavar{E}\ \isavar{ar}\ \isavar{ante}\ \isavar{Pr}\ {\isacharparenleft}{\kern0pt}\isaconst{Suc}\ \isavar{s}{\isacharparenright}{\kern0pt}\ \isactrlbold {\isadigit{0}}\ {\isadigit{0}}\isasep\isanewline%
}%
\SNIP{Hybrids-Paper-Statements:thm:rkhf-rkof+1-12}{%
{\isasymlbrakk}\isaconst{sri{\isacharunderscore}{\kern0pt}tab}\ \isavar{slt}\ \isavar{sR}\ \isavar{E}\ \isavar{ar}\ \isavar{lv}\ \isavar{ante}{\isacharsemicolon}{\kern0pt}\ \isaconst{sri{\isacharunderscore}{\kern0pt}tab{\isachardot}{\kern0pt}rkof}\ \isavar{E}\ \isavar{ar}\ \isavar{ante}\ \isavar{Pr}\ \isavar{s}\ \isavar{a}\ \isavar{ra}{\isasymrbrakk}\ {\isasymLongrightarrow}\ \isaconst{sri{\isacharunderscore}{\kern0pt}tab{\isachardot}{\kern0pt}rkof}\ \isavar{E}\ \isavar{ar}\ \isavar{ante}\ \isavar{Pr}\ {\isacharparenleft}{\kern0pt}\isaconst{Suc}\ \isavar{s}{\isacharparenright}{\kern0pt}\ {\isacharparenleft}{\kern0pt}\isactrlbold S\ \isavar{a}{\isacharparenright}{\kern0pt}\ {\isacharparenleft}{\kern0pt}\isaconst{Suc}\ \isavar{ra}{\isacharparenright}{\kern0pt}\isasep\isanewline%
}%
\SNIP{Hybrids-Paper-Statements:thm:rkhf-rkof+1-13}{%
{\isasymlbrakk}\isaconst{sri{\isacharunderscore}{\kern0pt}tab}\ \isavar{slt}\ \isavar{sR}\ \isavar{E}\ \isavar{ar}\ \isavar{lv}\ \isavar{ante}{\isacharsemicolon}{\kern0pt}\ \isaconst{sri{\isacharunderscore}{\kern0pt}tab{\isachardot}{\kern0pt}rkof}\ \isavar{E}\ \isavar{ar}\ \isavar{ante}\ \isavar{Pr}\ \isavar{s}\ \isavar{a}\ \isavar{na}{\isacharsemicolon}{\kern0pt}\ \isaconst{sri{\isacharunderscore}{\kern0pt}tab{\isachardot}{\kern0pt}rkof}\ \isavar{E}\ \isavar{ar}\ \isavar{ante}\ \isavar{Pr}\ \isavar{s}\ \isavar{b}\ \isavar{nb}{\isasymrbrakk}\ {\isasymLongrightarrow}\ \isaconst{sri{\isacharunderscore}{\kern0pt}tab{\isachardot}{\kern0pt}rkof}\ \isavar{E}\ \isavar{ar}\ \isavar{ante}\ \isavar{Pr}\ {\isacharparenleft}{\kern0pt}\isaconst{Suc}\ \isavar{s}{\isacharparenright}{\kern0pt}\ {\isacharparenleft}{\kern0pt}\isavar{a}\ \isactrlbold {\isacharequal}{\kern0pt}\ \isavar{b}{\isacharparenright}{\kern0pt}\ {\isasymlbrace}\isavar{na}\ {\isacharequal}{\kern0pt}\ \isavar{nb}{\isasymrbrace}\isasep\isanewline%
}%
\SNIP{Hybrids-Paper-Statements:thm:rkhf-rkof+1-14}{%
{\isasymlbrakk}\isaconst{sri{\isacharunderscore}{\kern0pt}tab}\ \isavar{slt}\ \isavar{sR}\ \isavar{E}\ \isavar{ar}\ \isavar{lv}\ \isavar{ante}{\isacharsemicolon}{\kern0pt}\ \isaconst{sri{\isacharunderscore}{\kern0pt}tab{\isachardot}{\kern0pt}rkof}\ \isavar{E}\ \isavar{ar}\ \isavar{ante}\ \isavar{Pr}\ \isavar{s}\ \isavar{a}\ {\isasymlbrace}\isaconst{False}{\isasymrbrace}{\isasymrbrakk}\ {\isasymLongrightarrow}\ \isaconst{sri{\isacharunderscore}{\kern0pt}tab{\isachardot}{\kern0pt}rkof}\ \isavar{E}\ \isavar{ar}\ \isavar{ante}\ \isavar{Pr}\ {\isacharparenleft}{\kern0pt}\isaconst{Suc}\ \isavar{s}{\isacharparenright}{\kern0pt}\ {\isacharparenleft}{\kern0pt}\isactrlbold {\isasymnot}\isavar{a}{\isacharparenright}{\kern0pt}\ {\isasymlbrace}\isaconst{True}{\isasymrbrace}\isasep\isanewline%
}%
\SNIP{Hybrids-Paper-Statements:thm:rkhf-rkof+1-15}{%
{\isasymlbrakk}\isaconst{sri{\isacharunderscore}{\kern0pt}tab}\ \isavar{slt}\ \isavar{sR}\ \isavar{E}\ \isavar{ar}\ \isavar{lv}\ \isavar{ante}{\isacharsemicolon}{\kern0pt}\ \isaconst{sri{\isacharunderscore}{\kern0pt}tab{\isachardot}{\kern0pt}rkof}\ \isavar{E}\ \isavar{ar}\ \isavar{ante}\ \isavar{Pr}\ \isavar{s}\ \isavar{a}\ {\isasymlbrace}\isaconst{True}{\isasymrbrace}{\isasymrbrakk}\ {\isasymLongrightarrow}\ \isaconst{sri{\isacharunderscore}{\kern0pt}tab{\isachardot}{\kern0pt}rkof}\ \isavar{E}\ \isavar{ar}\ \isavar{ante}\ \isavar{Pr}\ {\isacharparenleft}{\kern0pt}\isaconst{Suc}\ \isavar{s}{\isacharparenright}{\kern0pt}\ {\isacharparenleft}{\kern0pt}\isactrlbold {\isasymnot}\isavar{a}{\isacharparenright}{\kern0pt}\ {\isasymlbrace}\isaconst{False}{\isasymrbrace}\isasep\isanewline%
}%
\SNIP{Hybrids-Paper-Statements:thm:rkhf-rkof+1-16}{%
{\isasymlbrakk}\isaconst{sri{\isacharunderscore}{\kern0pt}tab}\ \isavar{slt}\ \isavar{sR}\ \isavar{E}\ \isavar{ar}\ \isavar{lv}\ \isavar{ante}{\isacharsemicolon}{\kern0pt}\ \isaconst{sri{\isacharunderscore}{\kern0pt}tab{\isachardot}{\kern0pt}rkof}\ \isavar{E}\ \isavar{ar}\ \isavar{ante}\ \isavar{Pr}\ \isavar{s}\ \isavar{a}\ {\isasymlbrace}\isaconst{True}{\isasymrbrace}{\isasymrbrakk}\ {\isasymLongrightarrow}\ \isaconst{sri{\isacharunderscore}{\kern0pt}tab{\isachardot}{\kern0pt}rkof}\ \isavar{E}\ \isavar{ar}\ \isavar{ante}\ \isavar{Pr}\ {\isacharparenleft}{\kern0pt}\isaconst{Suc}\ \isavar{s}{\isacharparenright}{\kern0pt}\ {\isacharparenleft}{\kern0pt}\isavar{a}\ \isactrlbold {\isasymor}\ \isavar{b}{\isacharparenright}{\kern0pt}\ {\isasymlbrace}\isaconst{True}{\isasymrbrace}\isasep\isanewline%
}%
\SNIP{Hybrids-Paper-Statements:thm:rkhf-rkof+1-17}{%
{\isasymlbrakk}\isaconst{sri{\isacharunderscore}{\kern0pt}tab}\ \isavar{slt}\ \isavar{sR}\ \isavar{E}\ \isavar{ar}\ \isavar{lv}\ \isavar{ante}{\isacharsemicolon}{\kern0pt}\ \isaconst{sri{\isacharunderscore}{\kern0pt}tab{\isachardot}{\kern0pt}rkof}\ \isavar{E}\ \isavar{ar}\ \isavar{ante}\ \isavar{Pr}\ \isavar{s}\ \isavar{b}\ {\isasymlbrace}\isaconst{True}{\isasymrbrace}{\isasymrbrakk}\ {\isasymLongrightarrow}\ \isaconst{sri{\isacharunderscore}{\kern0pt}tab{\isachardot}{\kern0pt}rkof}\ \isavar{E}\ \isavar{ar}\ \isavar{ante}\ \isavar{Pr}\ {\isacharparenleft}{\kern0pt}\isaconst{Suc}\ \isavar{s}{\isacharparenright}{\kern0pt}\ {\isacharparenleft}{\kern0pt}\isavar{a}\ \isactrlbold {\isasymor}\ \isavar{b}{\isacharparenright}{\kern0pt}\ {\isasymlbrace}\isaconst{True}{\isasymrbrace}\isasep\isanewline%
}%
\SNIP{Hybrids-Paper-Statements:thm:rkhf-rkof+1-18}{%
{\isasymlbrakk}\isaconst{sri{\isacharunderscore}{\kern0pt}tab}\ \isavar{slt}\ \isavar{sR}\ \isavar{E}\ \isavar{ar}\ \isavar{lv}\ \isavar{ante}{\isacharsemicolon}{\kern0pt}\ \isaconst{sri{\isacharunderscore}{\kern0pt}tab{\isachardot}{\kern0pt}rkof}\ \isavar{E}\ \isavar{ar}\ \isavar{ante}\ \isavar{Pr}\ \isavar{s}\ \isavar{a}\ {\isasymlbrace}\isaconst{False}{\isasymrbrace}{\isacharsemicolon}{\kern0pt}\ \isaconst{sri{\isacharunderscore}{\kern0pt}tab{\isachardot}{\kern0pt}rkof}\ \isavar{E}\ \isavar{ar}\ \isavar{ante}\ \isavar{Pr}\ \isavar{s}\ \isavar{b}\ {\isasymlbrace}\isaconst{False}{\isasymrbrace}{\isasymrbrakk}\ {\isasymLongrightarrow}\ \isaconst{sri{\isacharunderscore}{\kern0pt}tab{\isachardot}{\kern0pt}rkof}\ \isavar{E}\ \isavar{ar}\ \isavar{ante}\ \isavar{Pr}\ {\isacharparenleft}{\kern0pt}\isaconst{Suc}\ \isavar{s}{\isacharparenright}{\kern0pt}\ {\isacharparenleft}{\kern0pt}\isavar{a}\ \isactrlbold {\isasymor}\ \isavar{b}{\isacharparenright}{\kern0pt}\ {\isasymlbrace}\isaconst{False}{\isasymrbrace}\isasep\isanewline%
}%
\SNIP{Hybrids-Paper-Statements:thm:rkhf-rkof+1-19}{%
{\isasymlbrakk}\isaconst{sri{\isacharunderscore}{\kern0pt}tab}\ \isavar{slt}\ \isavar{sR}\ \isavar{E}\ \isavar{ar}\ \isavar{lv}\ \isavar{ante}{\isacharsemicolon}{\kern0pt}\ \isaconst{sri{\isacharunderscore}{\kern0pt}tab{\isachardot}{\kern0pt}rkhf}\ \isavar{E}\ \isavar{ar}\ \isavar{ante}\ \isavar{Pr}\ \isavar{s}\ \isavar{t}\ {\isacharparenleft}{\kern0pt}\isaconst{rkhR}\ {\isacharparenleft}{\kern0pt}\isaconst{rhLam}\ \isavar{b}{\isacharparenright}{\kern0pt}{\isacharparenright}{\kern0pt}{\isacharsemicolon}{\kern0pt}\ \isaconst{sri{\isacharunderscore}{\kern0pt}tab{\isachardot}{\kern0pt}rkof}\ \isavar{E}\ \isavar{ar}\ \isavar{ante}\ \isavar{Pr}\ \isavar{s}\ {\isacharparenleft}{\kern0pt}\isaconst{bsub}\ \isavar{u}\ \isavar{b}{\isacharparenright}{\kern0pt}\ \isavar{r}{\isasymrbrakk}\ {\isasymLongrightarrow}\ \isaconst{sri{\isacharunderscore}{\kern0pt}tab{\isachardot}{\kern0pt}rkof}\ \isavar{E}\ \isavar{ar}\ \isavar{ante}\ \isavar{Pr}\ {\isacharparenleft}{\kern0pt}\isaconst{Suc}\ \isavar{s}{\isacharparenright}{\kern0pt}\ {\isacharparenleft}{\kern0pt}\isavar{t}\ \isactrlbold {\isasymcdot}\ \isavar{u}{\isacharparenright}{\kern0pt}\ \isavar{r}\isasep\isanewline%
}%
\SNIP{Hybrids-Paper-Statements:thm:rkhf-rkof+1-20}{%
{\isasymlbrakk}\isaconst{sri{\isacharunderscore}{\kern0pt}tab}\ \isavar{slt}\ \isavar{sR}\ \isavar{E}\ \isavar{ar}\ \isavar{lv}\ \isavar{ante}{\isacharsemicolon}{\kern0pt}\ \isaconst{sri{\isacharunderscore}{\kern0pt}tab{\isachardot}{\kern0pt}rkhf}\ \isavar{E}\ \isavar{ar}\ \isavar{ante}\ \isavar{Pr}\ \isavar{s}\ \isavar{t}\ {\isacharparenleft}{\kern0pt}\isaconst{rkhR}\ {\isacharparenleft}{\kern0pt}\isaconst{rhR{\isadigit{2}}}\ \isavar{g}\ \isavar{h}{\isacharparenright}{\kern0pt}{\isacharparenright}{\kern0pt}{\isacharsemicolon}{\kern0pt}\ \isaconst{sri{\isacharunderscore}{\kern0pt}tab{\isachardot}{\kern0pt}rkof}\ \isavar{E}\ \isavar{ar}\ \isavar{ante}\ \isavar{Pr}\ \isavar{s}\ \isavar{m}\ {\isadigit{0}}{\isacharsemicolon}{\kern0pt}\ \isaconst{sri{\isacharunderscore}{\kern0pt}tab{\isachardot}{\kern0pt}rkof}\ \isavar{E}\ \isavar{ar}\ \isavar{ante}\ \isavar{Pr}\ \isavar{s}\ \isavar{g}\ \isavar{r}{\isasymrbrakk}\ {\isasymLongrightarrow}\ \isaconst{sri{\isacharunderscore}{\kern0pt}tab{\isachardot}{\kern0pt}rkof}\ \isavar{E}\ \isavar{ar}\ \isavar{ante}\ \isavar{Pr}\ {\isacharparenleft}{\kern0pt}\isaconst{Suc}\ \isavar{s}{\isacharparenright}{\kern0pt}\ {\isacharparenleft}{\kern0pt}\isavar{t}\ \isactrlbold {\isasymcdot}\ \isavar{m}{\isacharparenright}{\kern0pt}\ \isavar{r}\isasep\isanewline%
}%
\SNIP{Hybrids-Paper-Statements:thm:rkhf-rkof+1-21}{%
{\isasymlbrakk}\isaconst{sri{\isacharunderscore}{\kern0pt}tab}\ \isavar{slt}\ \isavar{sR}\ \isavar{E}\ \isavar{ar}\ \isavar{lv}\ \isavar{ante}{\isacharsemicolon}{\kern0pt}\ \isaconst{sri{\isacharunderscore}{\kern0pt}tab{\isachardot}{\kern0pt}rkhf}\ \isavar{E}\ \isavar{ar}\ \isavar{ante}\ \isavar{Pr}\ \isavar{s}\ \isavar{t}\ {\isacharparenleft}{\kern0pt}\isaconst{rkhR}\ {\isacharparenleft}{\kern0pt}\isaconst{rhR{\isadigit{2}}}\ \isavar{g}\ \isavar{h}{\isacharparenright}{\kern0pt}{\isacharparenright}{\kern0pt}{\isacharsemicolon}{\kern0pt}\ \isaconst{sri{\isacharunderscore}{\kern0pt}tab{\isachardot}{\kern0pt}rkof}\ \isavar{E}\ \isavar{ar}\ \isavar{ante}\ \isavar{Pr}\ \isavar{s}\ \isavar{m}\ {\isacharparenleft}{\kern0pt}\isaconst{Suc}\ \isavar{k}{\isacharparenright}{\kern0pt}{\isacharsemicolon}{\kern0pt}\ \isaconst{sri{\isacharunderscore}{\kern0pt}tab{\isachardot}{\kern0pt}rkof}\ \isavar{E}\ \isavar{ar}\ \isavar{ante}\ \isavar{Pr}\ \isavar{s}\ {\isacharparenleft}{\kern0pt}\isavar{h}\ \isactrlbold {\isasymcdot}\ {\isacharparenleft}{\kern0pt}\isactrlbold n\isavar{k}{\isacharparenright}{\kern0pt}\ \isactrlbold {\isasymcdot}\ {\isacharparenleft}{\kern0pt}\isactrlbold R\ \isactrlbold {\isasymcdot}\ \isavar{g}\ \isactrlbold {\isasymcdot}\ \isavar{h}\ \isactrlbold {\isasymcdot}\ {\isacharparenleft}{\kern0pt}\isactrlbold n\isavar{k}{\isacharparenright}{\kern0pt}{\isacharparenright}{\kern0pt}{\isacharparenright}{\kern0pt}\ \isavar{r}{\isasymrbrakk}\ {\isasymLongrightarrow}\ \isaconst{sri{\isacharunderscore}{\kern0pt}tab{\isachardot}{\kern0pt}rkof}\ \isavar{E}\ \isavar{ar}\ \isavar{ante}\ \isavar{Pr}\ {\isacharparenleft}{\kern0pt}\isaconst{Suc}\ \isavar{s}{\isacharparenright}{\kern0pt}\ {\isacharparenleft}{\kern0pt}\isavar{t}\ \isactrlbold {\isasymcdot}\ \isavar{m}{\isacharparenright}{\kern0pt}\ \isavar{r}\isasep\isanewline%
}%
\SNIP{Hybrids-Paper-Statements:thm:rkhf-rkof+1-22}{%
{\isasymlbrakk}\isaconst{sri{\isacharunderscore}{\kern0pt}tab}\ \isavar{slt}\ \isavar{sR}\ \isavar{E}\ \isavar{ar}\ \isavar{lv}\ \isavar{ante}{\isacharsemicolon}{\kern0pt}\ \isaconst{sri{\isacharunderscore}{\kern0pt}tab{\isachardot}{\kern0pt}rkhf}\ \isavar{E}\ \isavar{ar}\ \isavar{ante}\ \isavar{Pr}\ \isavar{s}\ \isavar{t}\ {\isacharparenleft}{\kern0pt}\isaconst{rkhR}\ \isaconst{rhA}{\isacharparenright}{\kern0pt}{\isacharsemicolon}{\kern0pt}\ {\isasymlbrace}\isavar{P}{\isasymrbrace}\ {\isasymle}\ \isavar{s}{\isacharsemicolon}{\kern0pt}\ \isavar{Pr}\ \isavar{P}\ {\isacharbraceleft}{\kern0pt}{\isacharbar}{\kern0pt}\isactrlbold v\isactrlsub {\isadigit{0}}\ \isactrlbold N{\isacharbar}{\kern0pt}{\isacharbraceright}{\kern0pt}\ {\isacharparenleft}{\kern0pt}{\isacharparenleft}{\kern0pt}{\isasymupharpoonleft}\isavar{u}{\isacharparenright}{\kern0pt}\ \isactrlbold {\isasymcdot}\ \isactrlbold v\isactrlsub {\isadigit{0}}{\isacharparenright}{\kern0pt}{\isasymrbrakk}\ {\isasymLongrightarrow}\ \isaconst{sri{\isacharunderscore}{\kern0pt}tab{\isachardot}{\kern0pt}rkof}\ \isavar{E}\ \isavar{ar}\ \isavar{ante}\ \isavar{Pr}\ {\isacharparenleft}{\kern0pt}\isaconst{Suc}\ \isavar{s}{\isacharparenright}{\kern0pt}\ {\isacharparenleft}{\kern0pt}\isavar{t}\ \isactrlbold {\isasymcdot}\ \isavar{u}{\isacharparenright}{\kern0pt}\ {\isasymlbrace}\isaconst{True}{\isasymrbrace}\isasep\isanewline%
}%
\SNIP{Hybrids-Paper-Statements:thm:rkhf-rkof+1-23}{%
{\isasymlbrakk}\isaconst{sri{\isacharunderscore}{\kern0pt}tab}\ \isavar{slt}\ \isavar{sR}\ \isavar{E}\ \isavar{ar}\ \isavar{lv}\ \isavar{ante}{\isacharsemicolon}{\kern0pt}\ \isaconst{sri{\isacharunderscore}{\kern0pt}tab{\isachardot}{\kern0pt}rkhf}\ \isavar{E}\ \isavar{ar}\ \isavar{ante}\ \isavar{Pr}\ \isavar{s}\ \isavar{t}\ {\isacharparenleft}{\kern0pt}\isaconst{rkhR}\ \isaconst{rhA}{\isacharparenright}{\kern0pt}{\isacharsemicolon}{\kern0pt}\ {\isasymlbrace}\isavar{P}{\isasymrbrace}\ {\isasymle}\ \isavar{s}{\isacharsemicolon}{\kern0pt}\ \isavar{Pr}\ \isavar{P}\ {\isasymemptyset}\ {\isacharparenleft}{\kern0pt}\isactrlbold {\isasymnot}\isavar{u}\ \isactrlbold {\isasymcdot}\ {\isacharparenleft}{\kern0pt}\isactrlbold n\isavar{i}{\isacharparenright}{\kern0pt}{\isacharparenright}{\kern0pt}{\isasymrbrakk}\ {\isasymLongrightarrow}\ \isaconst{sri{\isacharunderscore}{\kern0pt}tab{\isachardot}{\kern0pt}rkof}\ \isavar{E}\ \isavar{ar}\ \isavar{ante}\ \isavar{Pr}\ {\isacharparenleft}{\kern0pt}\isaconst{Suc}\ \isavar{s}{\isacharparenright}{\kern0pt}\ {\isacharparenleft}{\kern0pt}\isavar{t}\ \isactrlbold {\isasymcdot}\ \isavar{u}{\isacharparenright}{\kern0pt}\ {\isasymlbrace}\isaconst{False}{\isasymrbrace}\isasep\isanewline%
}%
\SNIP{Hybrids-Paper-Statements:thm:rkhf-rkof+1-24}{%
{\isasymlbrakk}\isaconst{sri{\isacharunderscore}{\kern0pt}tab}\ \isavar{slt}\ \isavar{sR}\ \isavar{E}\ \isavar{ar}\ \isavar{lv}\ \isavar{ante}{\isacharsemicolon}{\kern0pt}\ \isaconst{sri{\isacharunderscore}{\kern0pt}tab{\isachardot}{\kern0pt}rkhf}\ \isavar{E}\ \isavar{ar}\ \isavar{ante}\ \isavar{Pr}\ \isavar{s}\ \isavar{t}\ {\isacharparenleft}{\kern0pt}\isaconst{rkhI}\ \isavar{k}\ \isavar{ts}{\isacharparenright}{\kern0pt}{\isacharsemicolon}{\kern0pt}\ \isaconst{length}\ \isavar{ts}\ {\isacharequal}{\kern0pt}\ \isavar{ar}\ \isavar{k}{\isacharsemicolon}{\kern0pt}\ \isaconst{length}\ \isavar{ns}\ {\isacharequal}{\kern0pt}\ \isavar{ar}\ \isavar{k}{\isacharsemicolon}{\kern0pt}\ {\isasymforall}\isabound{i}{\isacharless}{\kern0pt}\isavar{ar}\ \isavar{k}{\isachardot}{\kern0pt}\ \isaconst{sri{\isacharunderscore}{\kern0pt}tab{\isachardot}{\kern0pt}rkof}\ \isavar{E}\ \isavar{ar}\ \isavar{ante}\ \isavar{Pr}\ \isavar{s}\ {\isacharparenleft}{\kern0pt}\isavar{ts}\ {\isacharbang}{\kern0pt}\ \isabound{i}{\isacharparenright}{\kern0pt}\ {\isacharparenleft}{\kern0pt}\isavar{ns}\ {\isacharbang}{\kern0pt}\ \isabound{i}{\isacharparenright}{\kern0pt}{\isacharsemicolon}{\kern0pt}\ {\isasymlbrace}\isavar{P}{\isasymrbrace}\ {\isasymle}\ \isavar{s}{\isacharsemicolon}{\kern0pt}\ \isavar{Pr}\ \isavar{P}\ {\isacharbraceleft}{\kern0pt}{\isacharbar}{\kern0pt}\isavar{ante}\ \isavar{k}\ {\isacharparenleft}{\kern0pt}\isaconst{map}\ \isaconst{trm{\isacharunderscore}{\kern0pt}num}\ \isavar{ns}{\isacharparenright}{\kern0pt}{\isacharbar}{\kern0pt}{\isacharbraceright}{\kern0pt}\ \isavar{b}{\isasymrbrakk}\ {\isasymLongrightarrow}\ \isaconst{sri{\isacharunderscore}{\kern0pt}tab{\isachardot}{\kern0pt}rkof}\ \isavar{E}\ \isavar{ar}\ \isavar{ante}\ \isavar{Pr}\ {\isacharparenleft}{\kern0pt}\isaconst{Suc}\ \isavar{s}{\isacharparenright}{\kern0pt}\ {\isacharparenleft}{\kern0pt}\isavar{t}\ \isactrlbold {\isasymcdot}\ \isavar{b}{\isacharparenright}{\kern0pt}\ {\isasymlbrace}\isaconst{True}{\isasymrbrace}}%
}%
\SNIP{Hybrids-Paper-Statements:setup:b69174ab8105f4cd+2-0-0}{%
hps{\isacharunderscore}{\kern0pt}prefer\ {\isacharbrackleft}{\kern0pt}{\isachardoublequote}{\kern0pt}grk{\isacharunderscore}{\kern0pt}ex{\isacharunderscore}{\kern0pt}A{\isadigit{0}}{\isachardoublequote}{\kern0pt}{\isacharcomma}{\kern0pt}\ {\isachardoublequote}{\kern0pt}grk{\isacharunderscore}{\kern0pt}ex{\isacharunderscore}{\kern0pt}id{\isachardoublequote}{\kern0pt}{\isacharcomma}{\kern0pt}\ {\isachardoublequote}{\kern0pt}gpg{\isacharunderscore}{\kern0pt}ctl{\isacharunderscore}{\kern0pt}PiNN{\isachardoublequote}{\kern0pt}{\isacharbrackright}{\kern0pt}%
}%
\SNIP{Hybrids-Paper-Statements:setup:b69174ab8105f4cd+2-0}{%
\isakeywordONE{setup}\isamarkupfalse%
\ {\Cartouche{Hybrids-Paper-Statements:setup:b69174ab8105f4cd+2}{0}{0}}%
\endisatagML
{\isafoldML}%
\isadelimML%
}%
\SNIP{Hybrids-Paper-Statements:context:gsig+2-0}{%
\isakeywordONE{context}\isamarkupfalse%
\ gsig%
}%
\SNIP{Hybrids-Paper-Statements:thm:W-allq+1-0}{%
\isakeywordONE{thm}\isamarkupfalse%
\ W{\isacharunderscore}{\kern0pt}allq%
\isanewline%
}%
\SNIP{Hybrids-Paper-Statements:thm:W-allq+1-1}{%
\isa{\isaconst{gsig}\ \isavar{W}\ \isavar{HS}\ {\isasymLongrightarrow}\ \isavar{W}\ {\isacharparenleft}{\kern0pt}\isaconst{allq}\ \isavar{b}{\isacharparenright}{\kern0pt}\ {\isacharequal}{\kern0pt}\ \isavar{W}\ \isavar{b}}%
}%
\SNIP{Hybrids-Paper-Statements:thm:W-lift+1-0}{%
\isakeywordONE{thm}\isamarkupfalse%
\ W{\isacharunderscore}{\kern0pt}lift%
\isanewline%
}%
\SNIP{Hybrids-Paper-Statements:thm:W-lift+1-1}{%
\isa{{\isasymlbrakk}\isaconst{gsig}\ \isavar{W}\ \isavar{HS}{\isacharsemicolon}{\kern0pt}\ \isavar{W}\ \isavar{c}{\isasymrbrakk}\ {\isasymLongrightarrow}\ \isavar{W}\ {\isacharparenleft}{\kern0pt}\isaconst{lift}\ \isavar{v}\ \isavar{n}\ \isavar{c}{\isacharparenright}{\kern0pt}}%
}%
\SNIP{Hybrids-Paper-Statements:thm:grk-W-spine+1-0}{%
\isakeywordONE{thm}\isamarkupfalse%
\ grk{\isacharunderscore}{\kern0pt}W{\isacharunderscore}{\kern0pt}spine%
\isanewline%
}%
\SNIP{Hybrids-Paper-Statements:thm:grk-W-spine+1-1}{%
\isa{\isaconst{gsig}\ \isavar{W}\ \isavar{HS}\ {\isasymLongrightarrow}\ \isavar{W}\ {\isacharparenleft}{\kern0pt}\isaconst{app{\isacharunderscore}{\kern0pt}spine}\ \isavar{t}\ \isavar{us}{\isacharparenright}{\kern0pt}\ {\isacharequal}{\kern0pt}\ {\isacharparenleft}{\kern0pt}\isavar{W}\ \isavar{t}\ {\isasymand}\ {\isacharparenleft}{\kern0pt}{\isasymforall}\isabound{u}{\isasymin}\isaconst{set}\ \isavar{us}{\isachardot}{\kern0pt}\ \isavar{W}\ \isabound{u}{\isacharparenright}{\kern0pt}{\isacharparenright}{\kern0pt}}%
}%
\SNIP{Hybrids-Paper-Statements:thm:rim-hyp-Wlv+1-0}{%
\isakeywordONE{thm}\isamarkupfalse%
\ rim{\isacharunderscore}{\kern0pt}hyp{\isacharunderscore}{\kern0pt}Wlv%
\isanewline%
}%
\SNIP{Hybrids-Paper-Statements:thm:rim-hyp-Wlv+1-1}{%
\isa{{\isasymlbrakk}\isaconst{gsig}\ \isavar{W}\ \isavar{HS}{\isacharsemicolon}{\kern0pt}\ {\isasymAnd}\isabound{D}\ \isabound{x}\ \isabound{x{\isacharprime}{\kern0pt}}\ \isabound{w}\ \isabound{es}\ \isabound{b}{\isachardot}{\kern0pt}\ {\isasymlbrakk}\isaconst{rim{\isacharunderscore}{\kern0pt}tsz}\ \isabound{D}\ {\isacharless}{\kern0pt}\ \isavar{L}{\isacharsemicolon}{\kern0pt}\ \isavar{W}\ \isabound{x}{\isacharsemicolon}{\kern0pt}\ \isavar{W}\ \isabound{x{\isacharprime}{\kern0pt}}{\isacharsemicolon}{\kern0pt}\ \isavar{W}\ \isabound{w}{\isacharsemicolon}{\kern0pt}\ {\isasymforall}\isabound{e}{\isasymin}\isaconst{set}\ \isabound{es}{\isachardot}{\kern0pt}\ \isavar{W}\ \isabound{e}{\isacharsemicolon}{\kern0pt}\ \isavar{W}\ \isabound{b}{\isasymrbrakk}\ {\isasymLongrightarrow}\ \isavar{W}\ {\isacharparenleft}{\kern0pt}\isavar{imp}\ \isabound{D}\ \isabound{x}\ \isabound{x{\isacharprime}{\kern0pt}}\ \isabound{w}\ \isabound{es}\ \isabound{b}{\isacharparenright}{\kern0pt}{\isacharsemicolon}{\kern0pt}\ \isaconst{rim{\isacharunderscore}{\kern0pt}tsz}\ \isavar{X}\ {\isasymle}\ \isavar{L}{\isacharsemicolon}{\kern0pt}\ {\isasymforall}\isabound{e}{\isasymin}\isaconst{set}\ \isavar{{\isasymrho}}{\isachardot}{\kern0pt}\ \isavar{W}\ \isabound{e}{\isacharsemicolon}{\kern0pt}\ \isavar{W}\ \isavar{x}{\isacharsemicolon}{\kern0pt}\ \isavar{W}\ \isavar{x{\isacharprime}{\kern0pt}}{\isacharsemicolon}{\kern0pt}\ \isavar{W}\ \isavar{w}{\isasymrbrakk}\ {\isasymLongrightarrow}\ \isavar{W}\ {\isacharparenleft}{\kern0pt}\isaconst{rim{\isacharunderscore}{\kern0pt}hyp}\ \isavar{imp}\ \isavar{X}\ \isavar{{\isasymtau}}\ \isavar{{\isasymrho}}\ \isavar{x}\ \isavar{x{\isacharprime}{\kern0pt}}\ \isavar{w}{\isacharparenright}{\kern0pt}}%
}%
\SNIP{Hybrids-Paper-Statements:thm:rim-per-Wlv+1-0}{%
\isakeywordONE{thm}\isamarkupfalse%
\ rim{\isacharunderscore}{\kern0pt}per{\isacharunderscore}{\kern0pt}Wlv%
\isanewline%
}%
\SNIP{Hybrids-Paper-Statements:thm:rim-per-Wlv+1-1}{%
\isa{{\isasymlbrakk}\isaconst{gsig}\ \isavar{W}\ \isavar{HS}{\isacharsemicolon}{\kern0pt}\ {\isasymAnd}\isabound{D}\ \isabound{x}\ \isabound{x{\isacharprime}{\kern0pt}}\ \isabound{w}\ \isabound{es}\ \isabound{b}{\isachardot}{\kern0pt}\ {\isasymlbrakk}\isaconst{rim{\isacharunderscore}{\kern0pt}tsz}\ \isabound{D}\ {\isacharless}{\kern0pt}\ \isavar{L}{\isacharsemicolon}{\kern0pt}\ \isavar{W}\ \isabound{x}{\isacharsemicolon}{\kern0pt}\ \isavar{W}\ \isabound{x{\isacharprime}{\kern0pt}}{\isacharsemicolon}{\kern0pt}\ \isavar{W}\ \isabound{w}{\isacharsemicolon}{\kern0pt}\ {\isasymforall}\isabound{e}{\isasymin}\isaconst{set}\ \isabound{es}{\isachardot}{\kern0pt}\ \isavar{W}\ \isabound{e}{\isacharsemicolon}{\kern0pt}\ \isavar{W}\ \isabound{b}{\isasymrbrakk}\ {\isasymLongrightarrow}\ \isavar{W}\ {\isacharparenleft}{\kern0pt}\isavar{imp}\ \isabound{D}\ \isabound{x}\ \isabound{x{\isacharprime}{\kern0pt}}\ \isabound{w}\ \isabound{es}\ \isabound{b}{\isacharparenright}{\kern0pt}{\isacharsemicolon}{\kern0pt}\ \isaconst{rim{\isacharunderscore}{\kern0pt}tsz}\ \isavar{X}\ {\isasymle}\ \isavar{L}{\isacharsemicolon}{\kern0pt}\ {\isasymforall}\isabound{e}{\isasymin}\isaconst{set}\ \isavar{{\isasymrho}}{\isachardot}{\kern0pt}\ \isavar{W}\ \isabound{e}{\isacharsemicolon}{\kern0pt}\ \isavar{W}\ \isavar{z}{\isacharsemicolon}{\kern0pt}\ \isavar{W}\ \isavar{z{\isacharprime}{\kern0pt}}{\isasymrbrakk}\ {\isasymLongrightarrow}\ \isavar{W}\ {\isacharparenleft}{\kern0pt}\isaconst{rim{\isacharunderscore}{\kern0pt}per}\ \isavar{imp}\ \isavar{X}\ \isavar{{\isasymtau}}\ \isavar{{\isasymrho}}\ \isavar{z}\ \isavar{z{\isacharprime}{\kern0pt}}{\isacharparenright}{\kern0pt}}%
}%
\SNIP{Hybrids-Paper-Statements:thm:rim-W-cmApp+1-0}{%
\isakeywordONE{thm}\isamarkupfalse%
\ rim{\isacharunderscore}{\kern0pt}W{\isacharunderscore}{\kern0pt}cmApp%
\isanewline%
}%
\SNIP{Hybrids-Paper-Statements:thm:rim-W-cmApp+1-1}{%
\isa{{\isasymlbrakk}\isaconst{gsig}\ \isavar{W}\ \isavar{HS}{\isacharsemicolon}{\kern0pt}\ \isavar{W}\ \isavar{a}{\isacharsemicolon}{\kern0pt}\ \isavar{W}\ \isavar{b}{\isasymrbrakk}\ {\isasymLongrightarrow}\ \isavar{W}\ {\isacharparenleft}{\kern0pt}\isaconst{rga{\isachardot}{\kern0pt}cmApp}\ \isavar{a}\ \isavar{b}{\isacharparenright}{\kern0pt}}%
}%
\SNIP{Hybrids-Paper-Statements:thm:rim-W-cmLk+1-0}{%
\isakeywordONE{thm}\isamarkupfalse%
\ rim{\isacharunderscore}{\kern0pt}W{\isacharunderscore}{\kern0pt}cmLk%
\isanewline%
}%
\SNIP{Hybrids-Paper-Statements:thm:rim-W-cmLk+1-1}{%
\isa{{\isasymlbrakk}\isaconst{gsig}\ \isavar{W}\ \isavar{HS}{\isacharsemicolon}{\kern0pt}\ {\isasymforall}\isabound{e}{\isasymin}\isaconst{set}\ \isavar{{\isasymrho}}{\isachardot}{\kern0pt}\ \isavar{W}\ \isabound{e}{\isasymrbrakk}\ {\isasymLongrightarrow}\ \isavar{W}\ {\isacharparenleft}{\kern0pt}\isaconst{rga{\isachardot}{\kern0pt}cmLk}\ \isavar{{\isasymrho}}\ \isavar{i}{\isacharparenright}{\kern0pt}}%
}%
\SNIP{Hybrids-Paper-Statements:thm:rim-W-cmVal+1-0}{%
\isakeywordONE{thm}\isamarkupfalse%
\ rim{\isacharunderscore}{\kern0pt}W{\isacharunderscore}{\kern0pt}cmVal%
\isanewline%
}%
\SNIP{Hybrids-Paper-Statements:thm:rim-W-cmVal+1-1}{%
\isa{{\isasymlbrakk}\isaconst{gsig}\ \isavar{W}\ \isavar{HS}{\isacharsemicolon}{\kern0pt}\ \isavar{W}\ \isavar{a}{\isacharsemicolon}{\kern0pt}\ \isavar{W}\ \isavar{b}{\isasymrbrakk}\ {\isasymLongrightarrow}\ \isavar{W}\ {\isacharparenleft}{\kern0pt}\isaconst{rga{\isachardot}{\kern0pt}cmVal}\ \isavar{a}\ \isavar{b}{\isacharparenright}{\kern0pt}}%
}%
\SNIP{Hybrids-Paper-Statements:thm:rim-W-dfP+1-0}{%
\isakeywordONE{thm}\isamarkupfalse%
\ rim{\isacharunderscore}{\kern0pt}W{\isacharunderscore}{\kern0pt}dfP%
\isanewline%
}%
\SNIP{Hybrids-Paper-Statements:thm:rim-W-dfP+1-1}{%
\isa{{\isasymlbrakk}\isaconst{gsig}\ \isavar{W}\ \isavar{HS}{\isacharsemicolon}{\kern0pt}\ \isavar{W}\ \isavar{a}{\isasymrbrakk}\ {\isasymLongrightarrow}\ \isavar{W}\ {\isacharparenleft}{\kern0pt}\isaconst{rga{\isachardot}{\kern0pt}dfP{\isadigit{0}}}\ \isavar{a}{\isacharparenright}{\kern0pt}\isasep\isanewline%
}%
\SNIP{Hybrids-Paper-Statements:thm:rim-W-dfP+1-2}{%
{\isasymlbrakk}\isaconst{gsig}\ \isavar{W}\ \isavar{HS}{\isacharsemicolon}{\kern0pt}\ \isavar{W}\ \isavar{a}{\isasymrbrakk}\ {\isasymLongrightarrow}\ \isavar{W}\ {\isacharparenleft}{\kern0pt}\isaconst{rga{\isachardot}{\kern0pt}dfP{\isadigit{1}}}\ \isavar{a}{\isacharparenright}{\kern0pt}}%
}%
\SNIP{Hybrids-Paper-Statements:thm:rim-W-gmkC+1-0}{%
\isakeywordONE{thm}\isamarkupfalse%
\ rim{\isacharunderscore}{\kern0pt}W{\isacharunderscore}{\kern0pt}gmkC%
\isanewline%
}%
\SNIP{Hybrids-Paper-Statements:thm:rim-W-gmkC+1-1}{%
\isa{{\isasymlbrakk}\isaconst{gsig}\ \isavar{W}\ \isavar{HS}{\isacharsemicolon}{\kern0pt}\ {\isasymforall}\isabound{e}{\isasymin}\isaconst{set}\ \isavar{{\isasymrho}}{\isachardot}{\kern0pt}\ \isavar{W}\ \isabound{e}{\isasymrbrakk}\ {\isasymLongrightarrow}\ \isavar{W}\ {\isacharparenleft}{\kern0pt}\isaconst{rga{\isachardot}{\kern0pt}gmkC}\ \isavar{t}\ \isavar{{\isasymrho}}{\isacharparenright}{\kern0pt}}%
}%
\SNIP{Hybrids-Paper-Statements:thm:rim-mat-W+1-0}{%
\isakeywordONE{thm}\isamarkupfalse%
\ rim{\isacharunderscore}{\kern0pt}mat{\isacharunderscore}{\kern0pt}W%
\isanewline%
}%
\SNIP{Hybrids-Paper-Statements:thm:rim-mat-W+1-1}{%
\isa{{\isasymlbrakk}\isaconst{gsig}\ \isavar{W}\ \isavar{HS}{\isacharsemicolon}{\kern0pt}\ {\isasymforall}\isabound{e}{\isasymin}\isaconst{set}\ \isavar{{\isasymrho}}{\isachardot}{\kern0pt}\ \isavar{W}\ \isabound{e}{\isacharsemicolon}{\kern0pt}\ \isavar{W}\ \isavar{x}{\isacharsemicolon}{\kern0pt}\ \isavar{W}\ \isavar{x{\isacharprime}{\kern0pt}}{\isacharsemicolon}{\kern0pt}\ \isavar{W}\ \isavar{w}{\isasymrbrakk}\ {\isasymLongrightarrow}\ \isavar{W}\ {\isacharparenleft}{\kern0pt}\isaconst{gmk{\isacharunderscore}{\kern0pt}mat}\ \isavar{X}\ \isavar{{\isasymtau}}\ \isavar{{\isasymrho}}\ \isavar{x}\ \isavar{x{\isacharprime}{\kern0pt}}\ \isavar{w}{\isacharparenright}{\kern0pt}}%
}%
\SNIP{Hybrids-Paper-Statements:context:sri-host+3-0}{%
\isakeywordONE{context}\isamarkupfalse%
\ sri{\isacharunderscore}{\kern0pt}host%
}%
\SNIP{Hybrids-Paper-Statements:thm:X-mono+1-0}{%
\isakeywordONE{thm}\isamarkupfalse%
\ X{\isacharunderscore}{\kern0pt}mono%
\isanewline%
}%
\SNIP{Hybrids-Paper-Statements:thm:X-mono+1-1}{%
\isa{{\isasymlbrakk}\isaconst{sri{\isacharunderscore}{\kern0pt}host}\ \isavar{slt}\ \isavar{sR}\ \isavar{E}\ \isavar{ar}\ \isavar{lv}\ \isavar{ante}\ \isavar{X}{\isacharsemicolon}{\kern0pt}\ \isaconst{set}\ \isavar{P}\ {\isasymsubseteq}\ \isaconst{set}\ \isavar{P{\isacharprime}{\kern0pt}}{\isacharsemicolon}{\kern0pt}\ \isavar{X}\ \isavar{P}\ \isavar{{\isasymGamma}}\ \isavar{c}{\isasymrbrakk}\ {\isasymLongrightarrow}\ \isavar{X}\ \isavar{P{\isacharprime}{\kern0pt}}\ \isavar{{\isasymGamma}}\ \isavar{c}}%
}%
\SNIP{Hybrids-Paper-Statements:thm:X-wff+1-0}{%
\isakeywordONE{thm}\isamarkupfalse%
\ X{\isacharunderscore}{\kern0pt}wff%
\isanewline%
}%
\SNIP{Hybrids-Paper-Statements:thm:X-wff+1-1}{%
\isa{{\isasymlbrakk}\isaconst{sri{\isacharunderscore}{\kern0pt}host}\ \isavar{slt}\ \isavar{sR}\ \isavar{E}\ \isavar{ar}\ \isavar{lv}\ \isavar{ante}\ \isavar{X}{\isacharsemicolon}{\kern0pt}\ {\isasymAnd}\isabound{{\isasymGamma}{\isacharprime}{\kern0pt}}\ \isabound{c{\isacharprime}{\kern0pt}}{\isachardot}{\kern0pt}\ \isavar{P}\ {\isasymC}{\isasymlbrakk}\isabound{{\isasymGamma}{\isacharprime}{\kern0pt}}\ {\isasymturnstile}\ \isabound{c{\isacharprime}{\kern0pt}}{\isasymrbrakk}\ {\isasymLongrightarrow}\ \isaconst{wftx}\ \isavar{E}\ \isabound{c{\isacharprime}{\kern0pt}}{\isacharsemicolon}{\kern0pt}\ \isavar{X}\ \isavar{P}\ \isavar{{\isasymGamma}}\ \isavar{c}{\isasymrbrakk}\ {\isasymLongrightarrow}\ \isaconst{wftx}\ \isavar{E}\ \isavar{c}}%
}%
\SNIP{Hybrids-Paper-Statements:thm:grk-cbody-bsub+1-0}{%
\isakeywordONE{thm}\isamarkupfalse%
\ grk{\isacharunderscore}{\kern0pt}cbody{\isacharunderscore}{\kern0pt}bsub%
\isanewline%
}%
\SNIP{Hybrids-Paper-Statements:thm:grk-cbody-bsub+1-1}{%
\isa{\isaconst{sri{\isacharunderscore}{\kern0pt}host}\ \isavar{slt}\ \isavar{sR}\ \isavar{E}\ \isavar{ar}\ \isavar{lv}\ \isavar{ante}\ \isavar{X}\ {\isasymLongrightarrow}\ \isaconst{bsub}\ \isavar{Y}\ {\isacharparenleft}{\kern0pt}\isaconst{sri{\isacharunderscore}{\kern0pt}F}\ \isavar{k}\ {\isacharparenleft}{\kern0pt}\isaconst{replicate}\ \isavar{n}\ \isactrlbold v\isactrlsub {\isadigit{0}}{\isacharparenright}{\kern0pt}\ {\isacharparenleft}{\kern0pt}{\isasymupharpoonleft}{\isacharparenleft}{\kern0pt}\isactrlbold {\isadigit{0}}\ \isactrlbold {\isacharequal}{\kern0pt}\ \isactrlbold n{\isadigit{1}}{\isacharparenright}{\kern0pt}{\isacharparenright}{\kern0pt}{\isacharparenright}{\kern0pt}\ {\isacharequal}{\kern0pt}\ \isaconst{sri{\isacharunderscore}{\kern0pt}F}\ \isavar{k}\ {\isacharparenleft}{\kern0pt}\isaconst{replicate}\ \isavar{n}\ \isavar{Y}{\isacharparenright}{\kern0pt}\ {\isacharparenleft}{\kern0pt}\isactrlbold {\isadigit{0}}\ \isactrlbold {\isacharequal}{\kern0pt}\ \isactrlbold n{\isadigit{1}}{\isacharparenright}{\kern0pt}}%
}%
\SNIP{Hybrids-Paper-Statements:thm:grk-cfix-step1+1-0}{%
\isakeywordONE{thm}\isamarkupfalse%
\ grk{\isacharunderscore}{\kern0pt}cfix{\isacharunderscore}{\kern0pt}step{\isadigit{1}}%
\isanewline%
}%
\SNIP{Hybrids-Paper-Statements:thm:grk-cfix-step1+1-1}{%
\isa{{\isasymlbrakk}\isaconst{sri{\isacharunderscore}{\kern0pt}host}\ \isavar{slt}\ \isavar{sR}\ \isavar{E}\ \isavar{ar}\ \isavar{lv}\ \isavar{ante}\ \isavar{X}{\isacharsemicolon}{\kern0pt}\ \isavar{k}\ {\isasymin}\ \isavar{E}{\isasymrbrakk}\ {\isasymLongrightarrow}\ \isaconst{hstepx}\ \isavar{E}\ {\isacharparenleft}{\kern0pt}\isaconst{sri{\isacharunderscore}{\kern0pt}host{\isachardot}{\kern0pt}grk{\isacharunderscore}{\kern0pt}cfix}\ \isavar{ar}\ \isavar{k}{\isacharparenright}{\kern0pt}\ {\isacharparenleft}{\kern0pt}\isaconst{sri{\isacharunderscore}{\kern0pt}host{\isachardot}{\kern0pt}grk{\isacharunderscore}{\kern0pt}cbody}\ \isavar{ar}\ \isavar{k}\ \isactrlbold {\isasymcdot}\ \isaconst{sri{\isacharunderscore}{\kern0pt}host{\isachardot}{\kern0pt}grk{\isacharunderscore}{\kern0pt}cfix}\ \isavar{ar}\ \isavar{k}{\isacharparenright}{\kern0pt}}%
}%
\SNIP{Hybrids-Paper-Statements:thm:grk-cfix-step2+1-0}{%
\isakeywordONE{thm}\isamarkupfalse%
\ grk{\isacharunderscore}{\kern0pt}cfix{\isacharunderscore}{\kern0pt}step{\isadigit{2}}%
\isanewline%
}%
\SNIP{Hybrids-Paper-Statements:thm:grk-cfix-step2+1-1}{%
\isa{{\isasymlbrakk}\isaconst{sri{\isacharunderscore}{\kern0pt}host}\ \isavar{slt}\ \isavar{sR}\ \isavar{E}\ \isavar{ar}\ \isavar{lv}\ \isavar{ante}\ \isavar{X}{\isacharsemicolon}{\kern0pt}\ \isavar{k}\ {\isasymin}\ \isavar{E}{\isasymrbrakk}\ {\isasymLongrightarrow}\ \isaconst{hstepx}\ \isavar{E}\ {\isacharparenleft}{\kern0pt}\isaconst{sri{\isacharunderscore}{\kern0pt}host{\isachardot}{\kern0pt}grk{\isacharunderscore}{\kern0pt}cbody}\ \isavar{ar}\ \isavar{k}\ \isactrlbold {\isasymcdot}\ \isaconst{sri{\isacharunderscore}{\kern0pt}host{\isachardot}{\kern0pt}grk{\isacharunderscore}{\kern0pt}cfix}\ \isavar{ar}\ \isavar{k}{\isacharparenright}{\kern0pt}\ {\isacharparenleft}{\kern0pt}\isaconst{sri{\isacharunderscore}{\kern0pt}F}\ \isavar{k}\ {\isacharparenleft}{\kern0pt}\isaconst{replicate}\ {\isacharparenleft}{\kern0pt}\isavar{ar}\ \isavar{k}{\isacharparenright}{\kern0pt}\ {\isacharparenleft}{\kern0pt}\isaconst{sri{\isacharunderscore}{\kern0pt}host{\isachardot}{\kern0pt}grk{\isacharunderscore}{\kern0pt}cfix}\ \isavar{ar}\ \isavar{k}{\isacharparenright}{\kern0pt}{\isacharparenright}{\kern0pt}\ {\isacharparenleft}{\kern0pt}\isactrlbold {\isadigit{0}}\ \isactrlbold {\isacharequal}{\kern0pt}\ \isactrlbold n{\isadigit{1}}{\isacharparenright}{\kern0pt}{\isacharparenright}{\kern0pt}}%
}%
\SNIP{Hybrids-Paper-Statements:thm:rkh-A+1-0}{%
\isakeywordONE{thm}\isamarkupfalse%
\ rkh{\isacharunderscore}{\kern0pt}A%
\isanewline%
}%
\SNIP{Hybrids-Paper-Statements:thm:rkh-A+1-1}{%
\isa{\isaconst{sri{\isacharunderscore}{\kern0pt}host}\ \isavar{slt}\ \isavar{sR}\ \isavar{E}\ \isavar{ar}\ \isavar{lv}\ \isavar{ante}\ \isavar{X}\ {\isasymLongrightarrow}\ \isaconst{sri{\isacharunderscore}{\kern0pt}host{\isachardot}{\kern0pt}rkh}\ \isavar{E}\ \isavar{ar}\ \isavar{lv}\ \isavar{ante}\ \isavar{X}\ \isavar{bnd}\ \isavar{L}\ \isavar{Kp}\ {\isacharparenleft}{\kern0pt}\isaconst{Suc}\ \isavar{s}{\isacharparenright}{\kern0pt}\ \isactrlbold A\ {\isacharparenleft}{\kern0pt}\isaconst{rkhR}\ \isaconst{rhA}{\isacharparenright}{\kern0pt}}%
}%
\SNIP{Hybrids-Paper-Statements:thm:rkh-I+1-0}{%
\isakeywordONE{thm}\isamarkupfalse%
\ rkh{\isacharunderscore}{\kern0pt}I%
\isanewline%
}%
\SNIP{Hybrids-Paper-Statements:thm:rkh-I+1-1}{%
\isa{{\isasymlbrakk}\isaconst{sri{\isacharunderscore}{\kern0pt}host}\ \isavar{slt}\ \isavar{sR}\ \isavar{E}\ \isavar{ar}\ \isavar{lv}\ \isavar{ante}\ \isavar{X}{\isacharsemicolon}{\kern0pt}\ \isavar{k}\ {\isasymin}\ \isavar{E}{\isacharsemicolon}{\kern0pt}\ \isavar{Kp}\ \isavar{k}{\isasymrbrakk}\ {\isasymLongrightarrow}\ \isaconst{sri{\isacharunderscore}{\kern0pt}host{\isachardot}{\kern0pt}rkh}\ \isavar{E}\ \isavar{ar}\ \isavar{lv}\ \isavar{ante}\ \isavar{X}\ \isavar{bnd}\ \isavar{L}\ \isavar{Kp}\ {\isacharparenleft}{\kern0pt}\isaconst{Suc}\ \isavar{s}{\isacharparenright}{\kern0pt}\ {\isacharparenleft}{\kern0pt}\isaconst{sri{\isacharunderscore}{\kern0pt}c}\ \isavar{k}{\isacharparenright}{\kern0pt}\ {\isacharparenleft}{\kern0pt}\isaconst{rkhI}\ \isavar{k}\ {\isacharbrackleft}{\kern0pt}{\isacharbrackright}{\kern0pt}{\isacharparenright}{\kern0pt}}%
}%
\SNIP{Hybrids-Paper-Statements:thm:rkh-Iapp+1-0}{%
\isakeywordONE{thm}\isamarkupfalse%
\ rkh{\isacharunderscore}{\kern0pt}Iapp%
\isanewline%
}%
\SNIP{Hybrids-Paper-Statements:thm:rkh-Iapp+1-1}{%
\isa{{\isasymlbrakk}\isaconst{sri{\isacharunderscore}{\kern0pt}host}\ \isavar{slt}\ \isavar{sR}\ \isavar{E}\ \isavar{ar}\ \isavar{lv}\ \isavar{ante}\ \isavar{X}{\isacharsemicolon}{\kern0pt}\ \isaconst{sri{\isacharunderscore}{\kern0pt}host{\isachardot}{\kern0pt}rkh}\ \isavar{E}\ \isavar{ar}\ \isavar{lv}\ \isavar{ante}\ \isavar{X}\ \isavar{bnd}\ \isavar{L}\ \isavar{Kp}\ \isavar{s}\ \isavar{t}\ {\isacharparenleft}{\kern0pt}\isaconst{rkhI}\ \isavar{k}\ \isavar{ts}{\isacharparenright}{\kern0pt}{\isacharsemicolon}{\kern0pt}\ \isaconst{length}\ \isavar{ts}\ {\isacharless}{\kern0pt}\ \isavar{ar}\ \isavar{k}{\isasymrbrakk}\ {\isasymLongrightarrow}\ \isaconst{sri{\isacharunderscore}{\kern0pt}host{\isachardot}{\kern0pt}rkh}\ \isavar{E}\ \isavar{ar}\ \isavar{lv}\ \isavar{ante}\ \isavar{X}\ \isavar{bnd}\ \isavar{L}\ \isavar{Kp}\ {\isacharparenleft}{\kern0pt}\isaconst{Suc}\ \isavar{s}{\isacharparenright}{\kern0pt}\ {\isacharparenleft}{\kern0pt}\isavar{t}\ \isactrlbold {\isasymcdot}\ \isavar{u}{\isacharparenright}{\kern0pt}\ {\isacharparenleft}{\kern0pt}\isaconst{rkhI}\ \isavar{k}\ {\isacharparenleft}{\kern0pt}\isavar{ts}\ {\isacharat}{\kern0pt}\ {\isacharbrackleft}{\kern0pt}\isavar{u}{\isacharbrackright}{\kern0pt}{\isacharparenright}{\kern0pt}{\isacharparenright}{\kern0pt}}%
}%
\SNIP{Hybrids-Paper-Statements:thm:rkh-R+1-0}{%
\isakeywordONE{thm}\isamarkupfalse%
\ rkh{\isacharunderscore}{\kern0pt}R%
\isanewline%
}%
\SNIP{Hybrids-Paper-Statements:thm:rkh-R+1-1}{%
\isa{\isaconst{sri{\isacharunderscore}{\kern0pt}host}\ \isavar{slt}\ \isavar{sR}\ \isavar{E}\ \isavar{ar}\ \isavar{lv}\ \isavar{ante}\ \isavar{X}\ {\isasymLongrightarrow}\ \isaconst{sri{\isacharunderscore}{\kern0pt}host{\isachardot}{\kern0pt}rkh}\ \isavar{E}\ \isavar{ar}\ \isavar{lv}\ \isavar{ante}\ \isavar{X}\ \isavar{bnd}\ \isavar{L}\ \isavar{Kp}\ {\isacharparenleft}{\kern0pt}\isaconst{Suc}\ \isavar{s}{\isacharparenright}{\kern0pt}\ \isactrlbold R\ {\isacharparenleft}{\kern0pt}\isaconst{rkhR}\ \isaconst{rhR{\isadigit{0}}}{\isacharparenright}{\kern0pt}}%
}%
\SNIP{Hybrids-Paper-Statements:thm:rkh-Rgh-inv+1-0}{%
\isakeywordONE{thm}\isamarkupfalse%
\ rkh{\isacharunderscore}{\kern0pt}Rgh{\isacharunderscore}{\kern0pt}inv%
\isanewline%
}%
\SNIP{Hybrids-Paper-Statements:thm:rkh-Rgh-inv+1-1}{%
\isa{{\isasymlbrakk}\isaconst{sri{\isacharunderscore}{\kern0pt}host}\ \isavar{slt}\ \isavar{sR}\ \isavar{E}\ \isavar{ar}\ \isavar{lv}\ \isavar{ante}\ \isavar{X}{\isacharsemicolon}{\kern0pt}\ \isaconst{sri{\isacharunderscore}{\kern0pt}host{\isachardot}{\kern0pt}rkh}\ \isavar{E}\ \isavar{ar}\ \isavar{lv}\ \isavar{ante}\ \isavar{X}\ \isavar{bnd}\ \isavar{L}\ \isavar{Kp}\ \isavar{s}\ {\isacharparenleft}{\kern0pt}\isactrlbold R\ \isactrlbold {\isasymcdot}\ \isavar{g}\ \isactrlbold {\isasymcdot}\ \isavar{h}{\isacharparenright}{\kern0pt}\ \isavar{w}{\isasymrbrakk}\ {\isasymLongrightarrow}\ \isavar{w}\ {\isacharequal}{\kern0pt}\ \isaconst{rkhR}\ {\isacharparenleft}{\kern0pt}\isaconst{rhR{\isadigit{2}}}\ \isavar{g}\ \isavar{h}{\isacharparenright}{\kern0pt}}%
}%
\SNIP{Hybrids-Paper-Statements:thm:rkh-appLam+1-0}{%
\isakeywordONE{thm}\isamarkupfalse%
\ rkh{\isacharunderscore}{\kern0pt}appLam%
\isanewline%
}%
\SNIP{Hybrids-Paper-Statements:thm:rkh-appLam+1-1}{%
\isa{{\isasymlbrakk}\isaconst{sri{\isacharunderscore}{\kern0pt}host}\ \isavar{slt}\ \isavar{sR}\ \isavar{E}\ \isavar{ar}\ \isavar{lv}\ \isavar{ante}\ \isavar{X}{\isacharsemicolon}{\kern0pt}\ \isaconst{sri{\isacharunderscore}{\kern0pt}host{\isachardot}{\kern0pt}rkh}\ \isavar{E}\ \isavar{ar}\ \isavar{lv}\ \isavar{ante}\ \isavar{X}\ \isavar{bnd}\ \isavar{L}\ \isavar{Kp}\ \isavar{s}\ \isavar{t}\ {\isacharparenleft}{\kern0pt}\isaconst{rkhR}\ {\isacharparenleft}{\kern0pt}\isaconst{rhLam}\ \isavar{b}{\isacharparenright}{\kern0pt}{\isacharparenright}{\kern0pt}{\isacharsemicolon}{\kern0pt}\ \isaconst{sri{\isacharunderscore}{\kern0pt}host{\isachardot}{\kern0pt}rkh}\ \isavar{E}\ \isavar{ar}\ \isavar{lv}\ \isavar{ante}\ \isavar{X}\ \isavar{bnd}\ \isavar{L}\ \isavar{Kp}\ \isavar{s}\ {\isacharparenleft}{\kern0pt}\isaconst{bsub}\ \isavar{u}\ \isavar{b}{\isacharparenright}{\kern0pt}\ \isavar{w}{\isasymrbrakk}\ {\isasymLongrightarrow}\ \isaconst{sri{\isacharunderscore}{\kern0pt}host{\isachardot}{\kern0pt}rkh}\ \isavar{E}\ \isavar{ar}\ \isavar{lv}\ \isavar{ante}\ \isavar{X}\ \isavar{bnd}\ \isavar{L}\ \isavar{Kp}\ {\isacharparenleft}{\kern0pt}\isaconst{Suc}\ \isavar{s}{\isacharparenright}{\kern0pt}\ {\isacharparenleft}{\kern0pt}\isavar{t}\ \isactrlbold {\isasymcdot}\ \isavar{u}{\isacharparenright}{\kern0pt}\ \isavar{w}}%
}%
\SNIP{Hybrids-Paper-Statements:thm:rkh-appR0+1-0}{%
\isakeywordONE{thm}\isamarkupfalse%
\ rkh{\isacharunderscore}{\kern0pt}appR{\isadigit{0}}%
\isanewline%
}%
\SNIP{Hybrids-Paper-Statements:thm:rkh-appR0+1-1}{%
\isa{{\isasymlbrakk}\isaconst{sri{\isacharunderscore}{\kern0pt}host}\ \isavar{slt}\ \isavar{sR}\ \isavar{E}\ \isavar{ar}\ \isavar{lv}\ \isavar{ante}\ \isavar{X}{\isacharsemicolon}{\kern0pt}\ \isaconst{sri{\isacharunderscore}{\kern0pt}host{\isachardot}{\kern0pt}rkh}\ \isavar{E}\ \isavar{ar}\ \isavar{lv}\ \isavar{ante}\ \isavar{X}\ \isavar{bnd}\ \isavar{L}\ \isavar{Kp}\ \isavar{s}\ \isavar{t}\ {\isacharparenleft}{\kern0pt}\isaconst{rkhR}\ {\isacharparenleft}{\kern0pt}\isaconst{rhR{\isadigit{2}}}\ \isavar{g}\ \isavar{h}{\isacharparenright}{\kern0pt}{\isacharparenright}{\kern0pt}{\isacharsemicolon}{\kern0pt}\ \isaconst{sri{\isacharunderscore}{\kern0pt}host{\isachardot}{\kern0pt}rko}\ \isavar{E}\ \isavar{ar}\ \isavar{lv}\ \isavar{ante}\ \isavar{X}\ \isavar{bnd}\ \isavar{L}\ \isavar{Kp}\ \isavar{s}\ \isavar{m}\ {\isadigit{0}}{\isacharsemicolon}{\kern0pt}\ \isaconst{sri{\isacharunderscore}{\kern0pt}host{\isachardot}{\kern0pt}rkh}\ \isavar{E}\ \isavar{ar}\ \isavar{lv}\ \isavar{ante}\ \isavar{X}\ \isavar{bnd}\ \isavar{L}\ \isavar{Kp}\ \isavar{s}\ \isavar{g}\ \isavar{w}{\isasymrbrakk}\ {\isasymLongrightarrow}\ \isaconst{sri{\isacharunderscore}{\kern0pt}host{\isachardot}{\kern0pt}rkh}\ \isavar{E}\ \isavar{ar}\ \isavar{lv}\ \isavar{ante}\ \isavar{X}\ \isavar{bnd}\ \isavar{L}\ \isavar{Kp}\ {\isacharparenleft}{\kern0pt}\isaconst{Suc}\ \isavar{s}{\isacharparenright}{\kern0pt}\ {\isacharparenleft}{\kern0pt}\isavar{t}\ \isactrlbold {\isasymcdot}\ \isavar{m}{\isacharparenright}{\kern0pt}\ \isavar{w}}%
}%
\SNIP{Hybrids-Paper-Statements:thm:rkh-appR1+1-0}{%
\isakeywordONE{thm}\isamarkupfalse%
\ rkh{\isacharunderscore}{\kern0pt}appR{\isadigit{1}}%
\isanewline%
}%
\SNIP{Hybrids-Paper-Statements:thm:rkh-appR1+1-1}{%
\isa{{\isasymlbrakk}\isaconst{sri{\isacharunderscore}{\kern0pt}host}\ \isavar{slt}\ \isavar{sR}\ \isavar{E}\ \isavar{ar}\ \isavar{lv}\ \isavar{ante}\ \isavar{X}{\isacharsemicolon}{\kern0pt}\ \isaconst{sri{\isacharunderscore}{\kern0pt}host{\isachardot}{\kern0pt}rkh}\ \isavar{E}\ \isavar{ar}\ \isavar{lv}\ \isavar{ante}\ \isavar{X}\ \isavar{bnd}\ \isavar{L}\ \isavar{Kp}\ \isavar{s}\ \isavar{t}\ {\isacharparenleft}{\kern0pt}\isaconst{rkhR}\ \isaconst{rhR{\isadigit{0}}}{\isacharparenright}{\kern0pt}{\isasymrbrakk}\ {\isasymLongrightarrow}\ \isaconst{sri{\isacharunderscore}{\kern0pt}host{\isachardot}{\kern0pt}rkh}\ \isavar{E}\ \isavar{ar}\ \isavar{lv}\ \isavar{ante}\ \isavar{X}\ \isavar{bnd}\ \isavar{L}\ \isavar{Kp}\ {\isacharparenleft}{\kern0pt}\isaconst{Suc}\ \isavar{s}{\isacharparenright}{\kern0pt}\ {\isacharparenleft}{\kern0pt}\isavar{t}\ \isactrlbold {\isasymcdot}\ \isavar{g}{\isacharparenright}{\kern0pt}\ {\isacharparenleft}{\kern0pt}\isaconst{rkhR}\ {\isacharparenleft}{\kern0pt}\isaconst{rhR{\isadigit{1}}}\ \isavar{g}{\isacharparenright}{\kern0pt}{\isacharparenright}{\kern0pt}}%
}%
\SNIP{Hybrids-Paper-Statements:thm:rkh-appR2+1-0}{%
\isakeywordONE{thm}\isamarkupfalse%
\ rkh{\isacharunderscore}{\kern0pt}appR{\isadigit{2}}%
\isanewline%
}%
\SNIP{Hybrids-Paper-Statements:thm:rkh-appR2+1-1}{%
\isa{{\isasymlbrakk}\isaconst{sri{\isacharunderscore}{\kern0pt}host}\ \isavar{slt}\ \isavar{sR}\ \isavar{E}\ \isavar{ar}\ \isavar{lv}\ \isavar{ante}\ \isavar{X}{\isacharsemicolon}{\kern0pt}\ \isaconst{sri{\isacharunderscore}{\kern0pt}host{\isachardot}{\kern0pt}rkh}\ \isavar{E}\ \isavar{ar}\ \isavar{lv}\ \isavar{ante}\ \isavar{X}\ \isavar{bnd}\ \isavar{L}\ \isavar{Kp}\ \isavar{s}\ \isavar{t}\ {\isacharparenleft}{\kern0pt}\isaconst{rkhR}\ {\isacharparenleft}{\kern0pt}\isaconst{rhR{\isadigit{1}}}\ \isavar{g}{\isacharparenright}{\kern0pt}{\isacharparenright}{\kern0pt}{\isasymrbrakk}\ {\isasymLongrightarrow}\ \isaconst{sri{\isacharunderscore}{\kern0pt}host{\isachardot}{\kern0pt}rkh}\ \isavar{E}\ \isavar{ar}\ \isavar{lv}\ \isavar{ante}\ \isavar{X}\ \isavar{bnd}\ \isavar{L}\ \isavar{Kp}\ {\isacharparenleft}{\kern0pt}\isaconst{Suc}\ \isavar{s}{\isacharparenright}{\kern0pt}\ {\isacharparenleft}{\kern0pt}\isavar{t}\ \isactrlbold {\isasymcdot}\ \isavar{h}{\isacharparenright}{\kern0pt}\ {\isacharparenleft}{\kern0pt}\isaconst{rkhR}\ {\isacharparenleft}{\kern0pt}\isaconst{rhR{\isadigit{2}}}\ \isavar{g}\ \isavar{h}{\isacharparenright}{\kern0pt}{\isacharparenright}{\kern0pt}}%
}%
\SNIP{Hybrids-Paper-Statements:thm:rkh-appRS+1-0}{%
\isakeywordONE{thm}\isamarkupfalse%
\ rkh{\isacharunderscore}{\kern0pt}appRS%
\isanewline%
}%
\SNIP{Hybrids-Paper-Statements:thm:rkh-appRS+1-1}{%
\isa{{\isasymlbrakk}\isaconst{sri{\isacharunderscore}{\kern0pt}host}\ \isavar{slt}\ \isavar{sR}\ \isavar{E}\ \isavar{ar}\ \isavar{lv}\ \isavar{ante}\ \isavar{X}{\isacharsemicolon}{\kern0pt}\ \isaconst{sri{\isacharunderscore}{\kern0pt}host{\isachardot}{\kern0pt}rkh}\ \isavar{E}\ \isavar{ar}\ \isavar{lv}\ \isavar{ante}\ \isavar{X}\ \isavar{bnd}\ \isavar{L}\ \isavar{Kp}\ \isavar{s}\ \isavar{t}\ {\isacharparenleft}{\kern0pt}\isaconst{rkhR}\ {\isacharparenleft}{\kern0pt}\isaconst{rhR{\isadigit{2}}}\ \isavar{g}\ \isavar{h}{\isacharparenright}{\kern0pt}{\isacharparenright}{\kern0pt}{\isacharsemicolon}{\kern0pt}\ \isaconst{sri{\isacharunderscore}{\kern0pt}host{\isachardot}{\kern0pt}rko}\ \isavar{E}\ \isavar{ar}\ \isavar{lv}\ \isavar{ante}\ \isavar{X}\ \isavar{bnd}\ \isavar{L}\ \isavar{Kp}\ \isavar{s}\ \isavar{m}\ {\isacharparenleft}{\kern0pt}\isaconst{Suc}\ \isavar{k}{\isacharparenright}{\kern0pt}{\isacharsemicolon}{\kern0pt}\ \isaconst{sri{\isacharunderscore}{\kern0pt}host{\isachardot}{\kern0pt}rkh}\ \isavar{E}\ \isavar{ar}\ \isavar{lv}\ \isavar{ante}\ \isavar{X}\ \isavar{bnd}\ \isavar{L}\ \isavar{Kp}\ \isavar{s}\ {\isacharparenleft}{\kern0pt}\isavar{h}\ \isactrlbold {\isasymcdot}\ {\isacharparenleft}{\kern0pt}\isactrlbold n\isavar{k}{\isacharparenright}{\kern0pt}\ \isactrlbold {\isasymcdot}\ {\isacharparenleft}{\kern0pt}\isactrlbold R\ \isactrlbold {\isasymcdot}\ \isavar{g}\ \isactrlbold {\isasymcdot}\ \isavar{h}\ \isactrlbold {\isasymcdot}\ {\isacharparenleft}{\kern0pt}\isactrlbold n\isavar{k}{\isacharparenright}{\kern0pt}{\isacharparenright}{\kern0pt}{\isacharparenright}{\kern0pt}\ \isavar{w}{\isasymrbrakk}\ {\isasymLongrightarrow}\ \isaconst{sri{\isacharunderscore}{\kern0pt}host{\isachardot}{\kern0pt}rkh}\ \isavar{E}\ \isavar{ar}\ \isavar{lv}\ \isavar{ante}\ \isavar{X}\ \isavar{bnd}\ \isavar{L}\ \isavar{Kp}\ {\isacharparenleft}{\kern0pt}\isaconst{Suc}\ \isavar{s}{\isacharparenright}{\kern0pt}\ {\isacharparenleft}{\kern0pt}\isavar{t}\ \isactrlbold {\isasymcdot}\ \isavar{m}{\isacharparenright}{\kern0pt}\ \isavar{w}}%
}%
\SNIP{Hybrids-Paper-Statements:thm:rkh-app-inv+1-0}{%
\isakeywordONE{thm}\isamarkupfalse%
\ rkh{\isacharunderscore}{\kern0pt}app{\isacharunderscore}{\kern0pt}inv%
\isanewline%
}%
\SNIP{Hybrids-Paper-Statements:thm:rkh-app-inv+1-1}{%
\isa{{\isasymlbrakk}\isaconst{sri{\isacharunderscore}{\kern0pt}host}\ \isavar{slt}\ \isavar{sR}\ \isavar{E}\ \isavar{ar}\ \isavar{lv}\ \isavar{ante}\ \isavar{X}{\isacharsemicolon}{\kern0pt}\ \isaconst{sri{\isacharunderscore}{\kern0pt}host{\isachardot}{\kern0pt}rkh}\ \isavar{E}\ \isavar{ar}\ \isavar{lv}\ \isavar{ante}\ \isavar{X}\ \isavar{bnd}\ \isavar{L}\ \isavar{Kp}\ \isavar{s}\ {\isacharparenleft}{\kern0pt}\isavar{t}\ \isactrlbold {\isasymcdot}\ \isavar{u}{\isacharparenright}{\kern0pt}\ \isavar{w}{\isasymrbrakk}\ {\isasymLongrightarrow}\ {\isasymexists}\isabound{s{\isacharprime}{\kern0pt}}{\isachardot}{\kern0pt}\ \isavar{s}\ {\isacharequal}{\kern0pt}\ \isaconst{Suc}\ \isabound{s{\isacharprime}{\kern0pt}}\ {\isasymand}\ {\isacharparenleft}{\kern0pt}\isaconst{sri{\isacharunderscore}{\kern0pt}host{\isachardot}{\kern0pt}rkh}\ \isavar{E}\ \isavar{ar}\ \isavar{lv}\ \isavar{ante}\ \isavar{X}\ \isavar{bnd}\ \isavar{L}\ \isavar{Kp}\ \isabound{s{\isacharprime}{\kern0pt}}\ \isavar{t}\ {\isacharparenleft}{\kern0pt}\isaconst{rkhR}\ \isaconst{rhR{\isadigit{0}}}{\isacharparenright}{\kern0pt}\ {\isasymand}\ \isavar{w}\ {\isacharequal}{\kern0pt}\ \isaconst{rkhR}\ {\isacharparenleft}{\kern0pt}\isaconst{rhR{\isadigit{1}}}\ \isavar{u}{\isacharparenright}{\kern0pt}\ {\isasymor}\ {\isacharparenleft}{\kern0pt}{\isasymexists}\isabound{g}{\isachardot}{\kern0pt}\ \isaconst{sri{\isacharunderscore}{\kern0pt}host{\isachardot}{\kern0pt}rkh}\ \isavar{E}\ \isavar{ar}\ \isavar{lv}\ \isavar{ante}\ \isavar{X}\ \isavar{bnd}\ \isavar{L}\ \isavar{Kp}\ \isabound{s{\isacharprime}{\kern0pt}}\ \isavar{t}\ {\isacharparenleft}{\kern0pt}\isaconst{rkhR}\ {\isacharparenleft}{\kern0pt}\isaconst{rhR{\isadigit{1}}}\ \isabound{g}{\isacharparenright}{\kern0pt}{\isacharparenright}{\kern0pt}\ {\isasymand}\ \isavar{w}\ {\isacharequal}{\kern0pt}\ \isaconst{rkhR}\ {\isacharparenleft}{\kern0pt}\isaconst{rhR{\isadigit{2}}}\ \isabound{g}\ \isavar{u}{\isacharparenright}{\kern0pt}{\isacharparenright}{\kern0pt}\ {\isasymor}\ {\isacharparenleft}{\kern0pt}{\isasymexists}\isabound{b}{\isachardot}{\kern0pt}\ \isaconst{sri{\isacharunderscore}{\kern0pt}host{\isachardot}{\kern0pt}rkh}\ \isavar{E}\ \isavar{ar}\ \isavar{lv}\ \isavar{ante}\ \isavar{X}\ \isavar{bnd}\ \isavar{L}\ \isavar{Kp}\ \isabound{s{\isacharprime}{\kern0pt}}\ \isavar{t}\ {\isacharparenleft}{\kern0pt}\isaconst{rkhR}\ {\isacharparenleft}{\kern0pt}\isaconst{rhLam}\ \isabound{b}{\isacharparenright}{\kern0pt}{\isacharparenright}{\kern0pt}\ {\isasymand}\ \isaconst{sri{\isacharunderscore}{\kern0pt}host{\isachardot}{\kern0pt}rkh}\ \isavar{E}\ \isavar{ar}\ \isavar{lv}\ \isavar{ante}\ \isavar{X}\ \isavar{bnd}\ \isavar{L}\ \isavar{Kp}\ \isabound{s{\isacharprime}{\kern0pt}}\ {\isacharparenleft}{\kern0pt}\isaconst{bsub}\ \isavar{u}\ \isabound{b}{\isacharparenright}{\kern0pt}\ \isavar{w}{\isacharparenright}{\kern0pt}\ {\isasymor}\ {\isacharparenleft}{\kern0pt}{\isasymexists}\isabound{g}\ \isabound{h}{\isachardot}{\kern0pt}\ \isaconst{sri{\isacharunderscore}{\kern0pt}host{\isachardot}{\kern0pt}rkh}\ \isavar{E}\ \isavar{ar}\ \isavar{lv}\ \isavar{ante}\ \isavar{X}\ \isavar{bnd}\ \isavar{L}\ \isavar{Kp}\ \isabound{s{\isacharprime}{\kern0pt}}\ \isavar{t}\ {\isacharparenleft}{\kern0pt}\isaconst{rkhR}\ {\isacharparenleft}{\kern0pt}\isaconst{rhR{\isadigit{2}}}\ \isabound{g}\ \isabound{h}{\isacharparenright}{\kern0pt}{\isacharparenright}{\kern0pt}\ {\isasymand}\ \isaconst{sri{\isacharunderscore}{\kern0pt}host{\isachardot}{\kern0pt}rko}\ \isavar{E}\ \isavar{ar}\ \isavar{lv}\ \isavar{ante}\ \isavar{X}\ \isavar{bnd}\ \isavar{L}\ \isavar{Kp}\ \isabound{s{\isacharprime}{\kern0pt}}\ \isavar{u}\ {\isadigit{0}}\ {\isasymand}\ \isaconst{sri{\isacharunderscore}{\kern0pt}host{\isachardot}{\kern0pt}rkh}\ \isavar{E}\ \isavar{ar}\ \isavar{lv}\ \isavar{ante}\ \isavar{X}\ \isavar{bnd}\ \isavar{L}\ \isavar{Kp}\ \isabound{s{\isacharprime}{\kern0pt}}\ \isabound{g}\ \isavar{w}{\isacharparenright}{\kern0pt}\ {\isasymor}\ {\isacharparenleft}{\kern0pt}{\isasymexists}\isabound{g}\ \isabound{h}\ \isabound{k}{\isachardot}{\kern0pt}\ \isaconst{sri{\isacharunderscore}{\kern0pt}host{\isachardot}{\kern0pt}rkh}\ \isavar{E}\ \isavar{ar}\ \isavar{lv}\ \isavar{ante}\ \isavar{X}\ \isavar{bnd}\ \isavar{L}\ \isavar{Kp}\ \isabound{s{\isacharprime}{\kern0pt}}\ \isavar{t}\ {\isacharparenleft}{\kern0pt}\isaconst{rkhR}\ {\isacharparenleft}{\kern0pt}\isaconst{rhR{\isadigit{2}}}\ \isabound{g}\ \isabound{h}{\isacharparenright}{\kern0pt}{\isacharparenright}{\kern0pt}\ {\isasymand}\ \isaconst{sri{\isacharunderscore}{\kern0pt}host{\isachardot}{\kern0pt}rko}\ \isavar{E}\ \isavar{ar}\ \isavar{lv}\ \isavar{ante}\ \isavar{X}\ \isavar{bnd}\ \isavar{L}\ \isavar{Kp}\ \isabound{s{\isacharprime}{\kern0pt}}\ \isavar{u}\ {\isacharparenleft}{\kern0pt}\isaconst{Suc}\ \isabound{k}{\isacharparenright}{\kern0pt}\ {\isasymand}\ \isaconst{sri{\isacharunderscore}{\kern0pt}host{\isachardot}{\kern0pt}rkh}\ \isavar{E}\ \isavar{ar}\ \isavar{lv}\ \isavar{ante}\ \isavar{X}\ \isavar{bnd}\ \isavar{L}\ \isavar{Kp}\ \isabound{s{\isacharprime}{\kern0pt}}\ {\isacharparenleft}{\kern0pt}\isabound{h}\ \isactrlbold {\isasymcdot}\ {\isacharparenleft}{\kern0pt}\isactrlbold n\isabound{k}{\isacharparenright}{\kern0pt}\ \isactrlbold {\isasymcdot}\ {\isacharparenleft}{\kern0pt}\isactrlbold R\ \isactrlbold {\isasymcdot}\ \isabound{g}\ \isactrlbold {\isasymcdot}\ \isabound{h}\ \isactrlbold {\isasymcdot}\ {\isacharparenleft}{\kern0pt}\isactrlbold n\isabound{k}{\isacharparenright}{\kern0pt}{\isacharparenright}{\kern0pt}{\isacharparenright}{\kern0pt}\ \isavar{w}{\isacharparenright}{\kern0pt}\ {\isasymor}\ {\isacharparenleft}{\kern0pt}{\isasymexists}\isabound{k}\ \isabound{ts}{\isachardot}{\kern0pt}\ \isaconst{sri{\isacharunderscore}{\kern0pt}host{\isachardot}{\kern0pt}rkh}\ \isavar{E}\ \isavar{ar}\ \isavar{lv}\ \isavar{ante}\ \isavar{X}\ \isavar{bnd}\ \isavar{L}\ \isavar{Kp}\ \isabound{s{\isacharprime}{\kern0pt}}\ \isavar{t}\ {\isacharparenleft}{\kern0pt}\isaconst{rkhI}\ \isabound{k}\ \isabound{ts}{\isacharparenright}{\kern0pt}\ {\isasymand}\ \isaconst{length}\ \isabound{ts}\ {\isacharless}{\kern0pt}\ \isavar{ar}\ \isabound{k}\ {\isasymand}\ \isavar{w}\ {\isacharequal}{\kern0pt}\ \isaconst{rkhI}\ \isabound{k}\ {\isacharparenleft}{\kern0pt}\isabound{ts}\ {\isacharat}{\kern0pt}\ {\isacharbrackleft}{\kern0pt}\isavar{u}{\isacharbrackright}{\kern0pt}{\isacharparenright}{\kern0pt}{\isacharparenright}{\kern0pt}{\isacharparenright}{\kern0pt}}%
}%
\SNIP{Hybrids-Paper-Statements:thm:rkh-c-inv+1-0}{%
\isakeywordONE{thm}\isamarkupfalse%
\ rkh{\isacharunderscore}{\kern0pt}c{\isacharunderscore}{\kern0pt}inv%
\isanewline%
}%
\SNIP{Hybrids-Paper-Statements:thm:rkh-c-inv+1-1}{%
\isa{{\isasymlbrakk}\isaconst{sri{\isacharunderscore}{\kern0pt}host}\ \isavar{slt}\ \isavar{sR}\ \isavar{E}\ \isavar{ar}\ \isavar{lv}\ \isavar{ante}\ \isavar{X}{\isacharsemicolon}{\kern0pt}\ \isaconst{sri{\isacharunderscore}{\kern0pt}host{\isachardot}{\kern0pt}rkh}\ \isavar{E}\ \isavar{ar}\ \isavar{lv}\ \isavar{ante}\ \isavar{X}\ \isavar{bnd}\ \isavar{L}\ \isavar{Kp}\ \isavar{s}\ {\isacharparenleft}{\kern0pt}\isaconst{sri{\isacharunderscore}{\kern0pt}c}\ \isavar{k}{\isacharparenright}{\kern0pt}\ \isavar{w}{\isacharsemicolon}{\kern0pt}\ \isavar{k}\ {\isasymin}\ \isavar{E}{\isasymrbrakk}\ {\isasymLongrightarrow}\ \isavar{w}\ {\isacharequal}{\kern0pt}\ \isaconst{rkhI}\ \isavar{k}\ {\isacharbrackleft}{\kern0pt}{\isacharbrackright}{\kern0pt}\ {\isasymand}\ \isavar{Kp}\ \isavar{k}}%
}%
\SNIP{Hybrids-Paper-Statements:thm:rkh-det-excl+1-0}{%
\isakeywordONE{thm}\isamarkupfalse%
\ rkh{\isacharunderscore}{\kern0pt}det{\isacharunderscore}{\kern0pt}excl%
\isanewline%
}%
\SNIP{Hybrids-Paper-Statements:thm:rkh-det-excl+1-1}{%
\isa{{\isasymlbrakk}\isaconst{sri{\isacharunderscore}{\kern0pt}host}\ \isavar{slt}\ \isavar{sR}\ \isavar{E}\ \isavar{ar}\ \isavar{lv}\ \isavar{ante}\ \isavar{X}{\isacharsemicolon}{\kern0pt}\ \isaconst{sri{\isacharunderscore}{\kern0pt}host{\isachardot}{\kern0pt}rkh}\ \isavar{E}\ \isavar{ar}\ \isavar{lv}\ \isavar{ante}\ \isavar{X}\ \isavar{bnd}\ \isavar{L}\ \isavar{Kp}\ \isavar{s}\ \isavar{t}\ \isavar{w}{\isasymrbrakk}\ {\isasymLongrightarrow}\ {\isacharparenleft}{\kern0pt}{\isasymforall}\isabound{s{\isacharprime}{\kern0pt}}\ \isabound{w{\isacharprime}{\kern0pt}}{\isachardot}{\kern0pt}\ \isaconst{sri{\isacharunderscore}{\kern0pt}host{\isachardot}{\kern0pt}rkh}\ \isavar{E}\ \isavar{ar}\ \isavar{lv}\ \isavar{ante}\ \isavar{X}\ \isavar{bnd}\ \isavar{L}\ \isavar{Kp}\ \isabound{s{\isacharprime}{\kern0pt}}\ \isavar{t}\ \isabound{w{\isacharprime}{\kern0pt}}\ {\isasymlongrightarrow}\ \isabound{w{\isacharprime}{\kern0pt}}\ {\isacharequal}{\kern0pt}\ \isavar{w}{\isacharparenright}{\kern0pt}\ {\isasymand}\ {\isacharparenleft}{\kern0pt}{\isasymforall}\isabound{s{\isacharprime}{\kern0pt}}\ \isabound{r}{\isachardot}{\kern0pt}\ {\isasymnot}\ \isaconst{sri{\isacharunderscore}{\kern0pt}host{\isachardot}{\kern0pt}rko}\ \isavar{E}\ \isavar{ar}\ \isavar{lv}\ \isavar{ante}\ \isavar{X}\ \isavar{bnd}\ \isavar{L}\ \isavar{Kp}\ \isabound{s{\isacharprime}{\kern0pt}}\ \isavar{t}\ \isabound{r}{\isacharparenright}{\kern0pt}}%
}%
\SNIP{Hybrids-Paper-Statements:thm:rkh-kI+1-0}{%
\isakeywordONE{thm}\isamarkupfalse%
\ rkh{\isacharunderscore}{\kern0pt}kI%
\isanewline%
}%
\SNIP{Hybrids-Paper-Statements:thm:rkh-kI+1-1}{%
\isa{{\isasymlbrakk}\isaconst{sri{\isacharunderscore}{\kern0pt}host}\ \isavar{slt}\ \isavar{sR}\ \isavar{E}\ \isavar{ar}\ \isavar{lv}\ \isavar{ante}\ \isavar{X}{\isacharsemicolon}{\kern0pt}\ \isaconst{sri{\isacharunderscore}{\kern0pt}host{\isachardot}{\kern0pt}rkh}\ \isavar{E}\ \isavar{ar}\ \isavar{lv}\ \isavar{ante}\ \isavar{X}\ \isavar{bnd}\ \isavar{L}\ \isavar{Kp}\ \isavar{s}\ \isavar{t}\ {\isacharparenleft}{\kern0pt}\isaconst{rkhI}\ \isavar{k}\ \isavar{ts}{\isacharparenright}{\kern0pt}{\isasymrbrakk}\ {\isasymLongrightarrow}\ \isavar{k}\ {\isasymin}\ \isavar{E}\ {\isasymand}\ \isavar{Kp}\ \isavar{k}\ {\isasymand}\ \isaconst{length}\ \isavar{ts}\ {\isasymle}\ \isavar{ar}\ \isavar{k}}%
}%
\SNIP{Hybrids-Paper-Statements:thm:rkh-lam+1-0}{%
\isakeywordONE{thm}\isamarkupfalse%
\ rkh{\isacharunderscore}{\kern0pt}lam%
\isanewline%
}%
\SNIP{Hybrids-Paper-Statements:thm:rkh-lam+1-1}{%
\isa{\isaconst{sri{\isacharunderscore}{\kern0pt}host}\ \isavar{slt}\ \isavar{sR}\ \isavar{E}\ \isavar{ar}\ \isavar{lv}\ \isavar{ante}\ \isavar{X}\ {\isasymLongrightarrow}\ \isaconst{sri{\isacharunderscore}{\kern0pt}host{\isachardot}{\kern0pt}rkh}\ \isavar{E}\ \isavar{ar}\ \isavar{lv}\ \isavar{ante}\ \isavar{X}\ \isavar{bnd}\ \isavar{L}\ \isavar{Kp}\ {\isacharparenleft}{\kern0pt}\isaconst{Suc}\ \isavar{s}{\isacharparenright}{\kern0pt}\ {\isacharparenleft}{\kern0pt}\isactrlbold {\isasymlambda}\isavar{b}{\isacharparenright}{\kern0pt}\ {\isacharparenleft}{\kern0pt}\isaconst{rkhR}\ {\isacharparenleft}{\kern0pt}\isaconst{rhLam}\ \isavar{b}{\isacharparenright}{\kern0pt}{\isacharparenright}{\kern0pt}}%
}%
\SNIP{Hybrids-Paper-Statements:thm:rkh-lam-inv+1-0}{%
\isakeywordONE{thm}\isamarkupfalse%
\ rkh{\isacharunderscore}{\kern0pt}lam{\isacharunderscore}{\kern0pt}inv%
\isanewline%
}%
\SNIP{Hybrids-Paper-Statements:thm:rkh-lam-inv+1-1}{%
\isa{{\isasymlbrakk}\isaconst{sri{\isacharunderscore}{\kern0pt}host}\ \isavar{slt}\ \isavar{sR}\ \isavar{E}\ \isavar{ar}\ \isavar{lv}\ \isavar{ante}\ \isavar{X}{\isacharsemicolon}{\kern0pt}\ \isaconst{sri{\isacharunderscore}{\kern0pt}host{\isachardot}{\kern0pt}rkh}\ \isavar{E}\ \isavar{ar}\ \isavar{lv}\ \isavar{ante}\ \isavar{X}\ \isavar{bnd}\ \isavar{L}\ \isavar{Kp}\ \isavar{s}\ {\isacharparenleft}{\kern0pt}\isactrlbold {\isasymlambda}\isavar{b}{\isacharparenright}{\kern0pt}\ \isavar{w}{\isasymrbrakk}\ {\isasymLongrightarrow}\ \isavar{w}\ {\isacharequal}{\kern0pt}\ \isaconst{rkhR}\ {\isacharparenleft}{\kern0pt}\isaconst{rhLam}\ \isavar{b}{\isacharparenright}{\kern0pt}}%
}%
\SNIP{Hybrids-Paper-Statements:thm:rkh-mono+1-0}{%
\isakeywordONE{thm}\isamarkupfalse%
\ rkh{\isacharunderscore}{\kern0pt}mono%
\isanewline%
}%
\SNIP{Hybrids-Paper-Statements:thm:rkh-mono+1-1}{%
\isa{{\isasymlbrakk}\isaconst{sri{\isacharunderscore}{\kern0pt}host}\ \isavar{slt}\ \isavar{sR}\ \isavar{E}\ \isavar{ar}\ \isavar{lv}\ \isavar{ante}\ \isavar{X}{\isacharsemicolon}{\kern0pt}\ \isaconst{sri{\isacharunderscore}{\kern0pt}host{\isachardot}{\kern0pt}rkh}\ \isavar{E}\ \isavar{ar}\ \isavar{lv}\ \isavar{ante}\ \isavar{X}\ \isavar{bnd}\ \isavar{L}\ \isavar{Kp}\ \isavar{s}\ \isavar{t}\ \isavar{w}{\isacharsemicolon}{\kern0pt}\ \isavar{s}\ {\isasymle}\ \isavar{s{\isacharprime}{\kern0pt}}{\isasymrbrakk}\ {\isasymLongrightarrow}\ \isaconst{sri{\isacharunderscore}{\kern0pt}host{\isachardot}{\kern0pt}rkh}\ \isavar{E}\ \isavar{ar}\ \isavar{lv}\ \isavar{ante}\ \isavar{X}\ \isavar{bnd}\ \isavar{L}\ \isavar{Kp}\ \isavar{s{\isacharprime}{\kern0pt}}\ \isavar{t}\ \isavar{w}}%
}%
\SNIP{Hybrids-Paper-Statements:thm:rkh-spine-cI+1-0}{%
\isakeywordONE{thm}\isamarkupfalse%
\ rkh{\isacharunderscore}{\kern0pt}spine{\isacharunderscore}{\kern0pt}cI%
\isanewline%
}%
\SNIP{Hybrids-Paper-Statements:thm:rkh-spine-cI+1-1}{%
\isa{{\isasymlbrakk}\isaconst{sri{\isacharunderscore}{\kern0pt}host}\ \isavar{slt}\ \isavar{sR}\ \isavar{E}\ \isavar{ar}\ \isavar{lv}\ \isavar{ante}\ \isavar{X}{\isacharsemicolon}{\kern0pt}\ \isavar{k}\ {\isasymin}\ \isavar{E}{\isacharsemicolon}{\kern0pt}\ \isavar{Kp}\ \isavar{k}{\isacharsemicolon}{\kern0pt}\ \isaconst{length}\ \isavar{ts}\ {\isasymle}\ \isavar{ar}\ \isavar{k}{\isasymrbrakk}\ {\isasymLongrightarrow}\ \isaconst{sri{\isacharunderscore}{\kern0pt}host{\isachardot}{\kern0pt}rkh}\ \isavar{E}\ \isavar{ar}\ \isavar{lv}\ \isavar{ante}\ \isavar{X}\ \isavar{bnd}\ \isavar{L}\ \isavar{Kp}\ {\isacharparenleft}{\kern0pt}\isaconst{Suc}\ {\isacharparenleft}{\kern0pt}\isaconst{length}\ \isavar{ts}{\isacharparenright}{\kern0pt}{\isacharparenright}{\kern0pt}\ {\isacharparenleft}{\kern0pt}\isaconst{app{\isacharunderscore}{\kern0pt}spine}\ {\isacharparenleft}{\kern0pt}\isaconst{sri{\isacharunderscore}{\kern0pt}c}\ \isavar{k}{\isacharparenright}{\kern0pt}\ \isavar{ts}{\isacharparenright}{\kern0pt}\ {\isacharparenleft}{\kern0pt}\isaconst{rkhI}\ \isavar{k}\ \isavar{ts}{\isacharparenright}{\kern0pt}}%
}%
\SNIP{Hybrids-Paper-Statements:thm:rkh-spine-c-inv+1-0}{%
\isakeywordONE{thm}\isamarkupfalse%
\ rkh{\isacharunderscore}{\kern0pt}spine{\isacharunderscore}{\kern0pt}c{\isacharunderscore}{\kern0pt}inv%
\isanewline%
}%
\SNIP{Hybrids-Paper-Statements:thm:rkh-spine-c-inv+1-1}{%
\isa{{\isasymlbrakk}\isaconst{sri{\isacharunderscore}{\kern0pt}host}\ \isavar{slt}\ \isavar{sR}\ \isavar{E}\ \isavar{ar}\ \isavar{lv}\ \isavar{ante}\ \isavar{X}{\isacharsemicolon}{\kern0pt}\ \isavar{k}\ {\isasymin}\ \isavar{E}{\isacharsemicolon}{\kern0pt}\ \isaconst{sri{\isacharunderscore}{\kern0pt}host{\isachardot}{\kern0pt}rkh}\ \isavar{E}\ \isavar{ar}\ \isavar{lv}\ \isavar{ante}\ \isavar{X}\ \isavar{bnd}\ \isavar{L}\ \isavar{Kp}\ \isavar{s}\ {\isacharparenleft}{\kern0pt}\isaconst{app{\isacharunderscore}{\kern0pt}spine}\ {\isacharparenleft}{\kern0pt}\isaconst{sri{\isacharunderscore}{\kern0pt}c}\ \isavar{k}{\isacharparenright}{\kern0pt}\ \isavar{ts}{\isacharparenright}{\kern0pt}\ \isavar{w}{\isasymrbrakk}\ {\isasymLongrightarrow}\ \isavar{w}\ {\isacharequal}{\kern0pt}\ \isaconst{rkhI}\ \isavar{k}\ \isavar{ts}}%
}%
\SNIP{Hybrids-Paper-Statements:thm:rkh-subf-stable+1-0}{%
\isakeywordONE{thm}\isamarkupfalse%
\ rkh{\isacharunderscore}{\kern0pt}subf{\isacharunderscore}{\kern0pt}stable%
\isanewline%
}%
\SNIP{Hybrids-Paper-Statements:thm:rkh-subf-stable+1-1}{%
\isa{{\isasymlbrakk}\isaconst{sri{\isacharunderscore}{\kern0pt}host}\ \isavar{slt}\ \isavar{sR}\ \isavar{E}\ \isavar{ar}\ \isavar{lv}\ \isavar{ante}\ \isavar{X}{\isacharsemicolon}{\kern0pt}\ \isaconst{sri{\isacharunderscore}{\kern0pt}host{\isachardot}{\kern0pt}rkh}\ \isavar{E}\ \isavar{ar}\ \isavar{lv}\ \isavar{ante}\ \isavar{X}\ \isavar{bnd}\ \isavar{L}\ \isavar{Kp}\ \isavar{s}\ \isavar{t}\ \isavar{w}{\isacharsemicolon}{\kern0pt}\ \isaconst{sri{\isacharunderscore}{\kern0pt}host{\isachardot}{\kern0pt}sri{\isacharunderscore}{\kern0pt}ws}\ \isavar{E}\ \isavar{{\isasymsigma}}{\isasymrbrakk}\ {\isasymLongrightarrow}\ {\isasymexists}\isabound{s{\isadigit{2}}}{\isachardot}{\kern0pt}\ \isaconst{sri{\isacharunderscore}{\kern0pt}host{\isachardot}{\kern0pt}rkh}\ \isavar{E}\ \isavar{ar}\ \isavar{lv}\ \isavar{ante}\ \isavar{X}\ \isavar{bnd}\ \isavar{L}\ \isavar{Kp}\ \isabound{s{\isadigit{2}}}\ {\isacharparenleft}{\kern0pt}\isavar{{\isasymsigma}}\ {\isasymdownharpoonleft}\ \isavar{t}{\isacharparenright}{\kern0pt}\ {\isacharparenleft}{\kern0pt}\isaconst{kdsubf}\ \isavar{{\isasymsigma}}\ \isavar{w}{\isacharparenright}{\kern0pt}}%
}%
\SNIP{Hybrids-Paper-Statements:thm:rko-0I+1-0}{%
\isakeywordONE{thm}\isamarkupfalse%
\ rko{\isacharunderscore}{\kern0pt}{\isadigit{0}}I%
\isanewline%
}%
\SNIP{Hybrids-Paper-Statements:thm:rko-0I+1-1}{%
\isa{\isaconst{sri{\isacharunderscore}{\kern0pt}host}\ \isavar{slt}\ \isavar{sR}\ \isavar{E}\ \isavar{ar}\ \isavar{lv}\ \isavar{ante}\ \isavar{X}\ {\isasymLongrightarrow}\ \isaconst{sri{\isacharunderscore}{\kern0pt}host{\isachardot}{\kern0pt}rko}\ \isavar{E}\ \isavar{ar}\ \isavar{lv}\ \isavar{ante}\ \isavar{X}\ \isavar{bnd}\ \isavar{L}\ \isavar{Kp}\ {\isacharparenleft}{\kern0pt}\isaconst{Suc}\ \isavar{s}{\isacharparenright}{\kern0pt}\ \isactrlbold {\isadigit{0}}\ {\isadigit{0}}}%
}%
\SNIP{Hybrids-Paper-Statements:thm:rko-0-inv+1-0}{%
\isakeywordONE{thm}\isamarkupfalse%
\ rko{\isacharunderscore}{\kern0pt}{\isadigit{0}}{\isacharunderscore}{\kern0pt}inv%
\isanewline%
}%
\SNIP{Hybrids-Paper-Statements:thm:rko-0-inv+1-1}{%
\isa{{\isasymlbrakk}\isaconst{sri{\isacharunderscore}{\kern0pt}host}\ \isavar{slt}\ \isavar{sR}\ \isavar{E}\ \isavar{ar}\ \isavar{lv}\ \isavar{ante}\ \isavar{X}{\isacharsemicolon}{\kern0pt}\ \isaconst{sri{\isacharunderscore}{\kern0pt}host{\isachardot}{\kern0pt}rko}\ \isavar{E}\ \isavar{ar}\ \isavar{lv}\ \isavar{ante}\ \isavar{X}\ \isavar{bnd}\ \isavar{L}\ \isavar{Kp}\ \isavar{s}\ \isactrlbold {\isadigit{0}}\ \isavar{r}{\isasymrbrakk}\ {\isasymLongrightarrow}\ \isavar{r}\ {\isacharequal}{\kern0pt}\ {\isadigit{0}}}%
}%
\SNIP{Hybrids-Paper-Statements:thm:rko-Aapp-inv+1-0}{%
\isakeywordONE{thm}\isamarkupfalse%
\ rko{\isacharunderscore}{\kern0pt}Aapp{\isacharunderscore}{\kern0pt}inv%
\isanewline%
}%
\SNIP{Hybrids-Paper-Statements:thm:rko-Aapp-inv+1-1}{%
\isa{{\isasymlbrakk}\isaconst{sri{\isacharunderscore}{\kern0pt}host}\ \isavar{slt}\ \isavar{sR}\ \isavar{E}\ \isavar{ar}\ \isavar{lv}\ \isavar{ante}\ \isavar{X}{\isacharsemicolon}{\kern0pt}\ \isaconst{sri{\isacharunderscore}{\kern0pt}host{\isachardot}{\kern0pt}rko}\ \isavar{E}\ \isavar{ar}\ \isavar{lv}\ \isavar{ante}\ \isavar{X}\ \isavar{bnd}\ {\isacharparenleft}{\kern0pt}\isaconst{sri{\isacharunderscore}{\kern0pt}host{\isachardot}{\kern0pt}sri{\isacharunderscore}{\kern0pt}L}\ \isavar{slt}\ \isavar{E}\ \isavar{ar}\ \isavar{lv}\ \isavar{ante}\ \isavar{X}\ \isavar{bnd}{\isacharparenright}{\kern0pt}\ {\isacharparenleft}{\kern0pt}{\isasymlambda}{\isacharunderscore}{\kern0pt}{\isachardot}{\kern0pt}\ \isaconst{True}{\isacharparenright}{\kern0pt}\ \isavar{s}\ {\isacharparenleft}{\kern0pt}\isactrlbold A\ \isactrlbold {\isasymcdot}\ \isavar{u}{\isacharparenright}{\kern0pt}\ \isavar{r}{\isacharsemicolon}{\kern0pt}\ {\isasymAnd}\isabound{s{\isacharprime}{\kern0pt}}\ \isabound{P}{\isachardot}{\kern0pt}\ {\isasymlbrakk}{\isasymlbrace}\isabound{P}{\isasymrbrace}\ {\isasymle}\ \isabound{s{\isacharprime}{\kern0pt}}{\isacharsemicolon}{\kern0pt}\ \isaconst{prf{\isacharunderscore}{\kern0pt}derives{\isachardot}{\kern0pt}proves}\ {\isacharparenleft}{\kern0pt}\isaconst{sri{\isacharunderscore}{\kern0pt}host{\isachardot}{\kern0pt}sri{\isacharunderscore}{\kern0pt}derives}\ \isavar{E}\ \isavar{ar}\ \isavar{ante}\ \isavar{X}\ \isavar{bnd}{\isacharparenright}{\kern0pt}\ \isabound{P}\ {\isacharbraceleft}{\kern0pt}{\isacharbar}{\kern0pt}\isactrlbold v\isactrlsub {\isadigit{0}}\ \isactrlbold N{\isacharbar}{\kern0pt}{\isacharbraceright}{\kern0pt}\ {\isacharparenleft}{\kern0pt}{\isacharparenleft}{\kern0pt}{\isasymupharpoonleft}\isavar{u}{\isacharparenright}{\kern0pt}\ \isactrlbold {\isasymcdot}\ \isactrlbold v\isactrlsub {\isadigit{0}}{\isacharparenright}{\kern0pt}{\isacharsemicolon}{\kern0pt}\ {\isasymforall}\isabound{n}{\isachardot}{\kern0pt}\ {\isasymexists}\isabound{sn}{\isachardot}{\kern0pt}\ \isaconst{sri{\isacharunderscore}{\kern0pt}host{\isachardot}{\kern0pt}rko}\ \isavar{E}\ \isavar{ar}\ \isavar{lv}\ \isavar{ante}\ \isavar{X}\ \isavar{bnd}\ {\isacharparenleft}{\kern0pt}\isaconst{sri{\isacharunderscore}{\kern0pt}host{\isachardot}{\kern0pt}sri{\isacharunderscore}{\kern0pt}L}\ \isavar{slt}\ \isavar{E}\ \isavar{ar}\ \isavar{lv}\ \isavar{ante}\ \isavar{X}\ \isavar{bnd}{\isacharparenright}{\kern0pt}\ {\isacharparenleft}{\kern0pt}{\isasymlambda}{\isacharunderscore}{\kern0pt}{\isachardot}{\kern0pt}\ \isaconst{True}{\isacharparenright}{\kern0pt}\ \isabound{sn}\ {\isacharparenleft}{\kern0pt}\isavar{u}\ \isactrlbold {\isasymcdot}\ {\isacharparenleft}{\kern0pt}\isactrlbold n\isabound{n}{\isacharparenright}{\kern0pt}{\isacharparenright}{\kern0pt}\ {\isasymlbrace}\isaconst{True}{\isasymrbrace}{\isacharsemicolon}{\kern0pt}\ \isavar{r}\ {\isacharequal}{\kern0pt}\ {\isasymlbrace}\isaconst{True}{\isasymrbrace}{\isasymrbrakk}\ {\isasymLongrightarrow}\ \isavar{thesis}{\isacharsemicolon}{\kern0pt}\ {\isasymAnd}\isabound{i}\ \isabound{P}\ \isabound{si}{\isachardot}{\kern0pt}\ {\isasymlbrakk}\isaconst{prf{\isacharunderscore}{\kern0pt}derives{\isachardot}{\kern0pt}proves}\ {\isacharparenleft}{\kern0pt}\isaconst{sri{\isacharunderscore}{\kern0pt}host{\isachardot}{\kern0pt}sri{\isacharunderscore}{\kern0pt}derives}\ \isavar{E}\ \isavar{ar}\ \isavar{ante}\ \isavar{X}\ \isavar{bnd}{\isacharparenright}{\kern0pt}\ \isabound{P}\ {\isasymemptyset}\ {\isacharparenleft}{\kern0pt}\isactrlbold {\isasymnot}\isavar{u}\ \isactrlbold {\isasymcdot}\ {\isacharparenleft}{\kern0pt}\isactrlbold n\isabound{i}{\isacharparenright}{\kern0pt}{\isacharparenright}{\kern0pt}{\isacharsemicolon}{\kern0pt}\ \isaconst{sri{\isacharunderscore}{\kern0pt}host{\isachardot}{\kern0pt}rko}\ \isavar{E}\ \isavar{ar}\ \isavar{lv}\ \isavar{ante}\ \isavar{X}\ \isavar{bnd}\ {\isacharparenleft}{\kern0pt}\isaconst{sri{\isacharunderscore}{\kern0pt}host{\isachardot}{\kern0pt}sri{\isacharunderscore}{\kern0pt}L}\ \isavar{slt}\ \isavar{E}\ \isavar{ar}\ \isavar{lv}\ \isavar{ante}\ \isavar{X}\ \isavar{bnd}{\isacharparenright}{\kern0pt}\ {\isacharparenleft}{\kern0pt}{\isasymlambda}{\isacharunderscore}{\kern0pt}{\isachardot}{\kern0pt}\ \isaconst{True}{\isacharparenright}{\kern0pt}\ \isabound{si}\ {\isacharparenleft}{\kern0pt}\isavar{u}\ \isactrlbold {\isasymcdot}\ {\isacharparenleft}{\kern0pt}\isactrlbold n\isabound{i}{\isacharparenright}{\kern0pt}{\isacharparenright}{\kern0pt}\ {\isasymlbrace}\isaconst{False}{\isasymrbrace}{\isacharsemicolon}{\kern0pt}\ \isavar{r}\ {\isacharequal}{\kern0pt}\ {\isasymlbrace}\isaconst{False}{\isasymrbrace}{\isasymrbrakk}\ {\isasymLongrightarrow}\ \isavar{thesis}{\isasymrbrakk}\ {\isasymLongrightarrow}\ \isavar{thesis}}%
}%
\SNIP{Hybrids-Paper-Statements:thm:rko-allF+1-0}{%
\isakeywordONE{thm}\isamarkupfalse%
\ rko{\isacharunderscore}{\kern0pt}allF%
\isanewline%
}%
\SNIP{Hybrids-Paper-Statements:thm:rko-allF+1-1}{%
\isa{{\isasymlbrakk}\isaconst{sri{\isacharunderscore}{\kern0pt}host}\ \isavar{slt}\ \isavar{sR}\ \isavar{E}\ \isavar{ar}\ \isavar{lv}\ \isavar{ante}\ \isavar{X}{\isacharsemicolon}{\kern0pt}\ \isaconst{sri{\isacharunderscore}{\kern0pt}host{\isachardot}{\kern0pt}rkh}\ \isavar{E}\ \isavar{ar}\ \isavar{lv}\ \isavar{ante}\ \isavar{X}\ \isavar{bnd}\ \isavar{L}\ \isavar{Kp}\ \isavar{s}\ \isavar{t}\ {\isacharparenleft}{\kern0pt}\isaconst{rkhR}\ \isaconst{rhA}{\isacharparenright}{\kern0pt}{\isacharsemicolon}{\kern0pt}\ {\isasymlbrace}\isavar{P}{\isasymrbrace}\ {\isasymle}\ \isavar{s}{\isacharsemicolon}{\kern0pt}\ \isaconst{prf{\isacharunderscore}{\kern0pt}derives{\isachardot}{\kern0pt}proves}\ {\isacharparenleft}{\kern0pt}\isaconst{sri{\isacharunderscore}{\kern0pt}host{\isachardot}{\kern0pt}sri{\isacharunderscore}{\kern0pt}derives}\ \isavar{E}\ \isavar{ar}\ \isavar{ante}\ \isavar{X}\ \isavar{bnd}{\isacharparenright}{\kern0pt}\ \isavar{P}\ {\isasymemptyset}\ {\isacharparenleft}{\kern0pt}\isactrlbold {\isasymnot}\isavar{u}\ \isactrlbold {\isasymcdot}\ {\isacharparenleft}{\kern0pt}\isactrlbold n\isavar{i}{\isacharparenright}{\kern0pt}{\isacharparenright}{\kern0pt}{\isacharsemicolon}{\kern0pt}\ {\isasymexists}\isabound{si}{\isachardot}{\kern0pt}\ \isaconst{sri{\isacharunderscore}{\kern0pt}host{\isachardot}{\kern0pt}rko}\ \isavar{E}\ \isavar{ar}\ \isavar{lv}\ \isavar{ante}\ \isavar{X}\ \isavar{bnd}\ \isavar{L}\ \isavar{Kp}\ \isabound{si}\ {\isacharparenleft}{\kern0pt}\isavar{u}\ \isactrlbold {\isasymcdot}\ {\isacharparenleft}{\kern0pt}\isactrlbold n\isavar{i}{\isacharparenright}{\kern0pt}{\isacharparenright}{\kern0pt}\ {\isasymlbrace}\isaconst{False}{\isasymrbrace}{\isasymrbrakk}\ {\isasymLongrightarrow}\ \isaconst{sri{\isacharunderscore}{\kern0pt}host{\isachardot}{\kern0pt}rko}\ \isavar{E}\ \isavar{ar}\ \isavar{lv}\ \isavar{ante}\ \isavar{X}\ \isavar{bnd}\ \isavar{L}\ \isavar{Kp}\ {\isacharparenleft}{\kern0pt}\isaconst{Suc}\ \isavar{s}{\isacharparenright}{\kern0pt}\ {\isacharparenleft}{\kern0pt}\isavar{t}\ \isactrlbold {\isasymcdot}\ \isavar{u}{\isacharparenright}{\kern0pt}\ {\isasymlbrace}\isaconst{False}{\isasymrbrace}}%
}%
\SNIP{Hybrids-Paper-Statements:thm:rko-allT+1-0}{%
\isakeywordONE{thm}\isamarkupfalse%
\ rko{\isacharunderscore}{\kern0pt}allT%
\isanewline%
}%
\SNIP{Hybrids-Paper-Statements:thm:rko-allT+1-1}{%
\isa{{\isasymlbrakk}\isaconst{sri{\isacharunderscore}{\kern0pt}host}\ \isavar{slt}\ \isavar{sR}\ \isavar{E}\ \isavar{ar}\ \isavar{lv}\ \isavar{ante}\ \isavar{X}{\isacharsemicolon}{\kern0pt}\ \isaconst{sri{\isacharunderscore}{\kern0pt}host{\isachardot}{\kern0pt}rkh}\ \isavar{E}\ \isavar{ar}\ \isavar{lv}\ \isavar{ante}\ \isavar{X}\ \isavar{bnd}\ \isavar{L}\ \isavar{Kp}\ \isavar{s}\ \isavar{t}\ {\isacharparenleft}{\kern0pt}\isaconst{rkhR}\ \isaconst{rhA}{\isacharparenright}{\kern0pt}{\isacharsemicolon}{\kern0pt}\ {\isasymlbrace}\isavar{P}{\isasymrbrace}\ {\isasymle}\ \isavar{s}{\isacharsemicolon}{\kern0pt}\ \isaconst{prf{\isacharunderscore}{\kern0pt}derives{\isachardot}{\kern0pt}proves}\ {\isacharparenleft}{\kern0pt}\isaconst{sri{\isacharunderscore}{\kern0pt}host{\isachardot}{\kern0pt}sri{\isacharunderscore}{\kern0pt}derives}\ \isavar{E}\ \isavar{ar}\ \isavar{ante}\ \isavar{X}\ \isavar{bnd}{\isacharparenright}{\kern0pt}\ \isavar{P}\ {\isacharbraceleft}{\kern0pt}{\isacharbar}{\kern0pt}\isactrlbold v\isactrlsub {\isadigit{0}}\ \isactrlbold N{\isacharbar}{\kern0pt}{\isacharbraceright}{\kern0pt}\ {\isacharparenleft}{\kern0pt}{\isacharparenleft}{\kern0pt}{\isasymupharpoonleft}\isavar{u}{\isacharparenright}{\kern0pt}\ \isactrlbold {\isasymcdot}\ \isactrlbold v\isactrlsub {\isadigit{0}}{\isacharparenright}{\kern0pt}{\isacharsemicolon}{\kern0pt}\ {\isasymforall}\isabound{n}{\isachardot}{\kern0pt}\ {\isasymexists}\isabound{sn}{\isachardot}{\kern0pt}\ \isaconst{sri{\isacharunderscore}{\kern0pt}host{\isachardot}{\kern0pt}rko}\ \isavar{E}\ \isavar{ar}\ \isavar{lv}\ \isavar{ante}\ \isavar{X}\ \isavar{bnd}\ \isavar{L}\ \isavar{Kp}\ \isabound{sn}\ {\isacharparenleft}{\kern0pt}\isavar{u}\ \isactrlbold {\isasymcdot}\ {\isacharparenleft}{\kern0pt}\isactrlbold n\isabound{n}{\isacharparenright}{\kern0pt}{\isacharparenright}{\kern0pt}\ {\isasymlbrace}\isaconst{True}{\isasymrbrace}{\isasymrbrakk}\ {\isasymLongrightarrow}\ \isaconst{sri{\isacharunderscore}{\kern0pt}host{\isachardot}{\kern0pt}rko}\ \isavar{E}\ \isavar{ar}\ \isavar{lv}\ \isavar{ante}\ \isavar{X}\ \isavar{bnd}\ \isavar{L}\ \isavar{Kp}\ {\isacharparenleft}{\kern0pt}\isaconst{Suc}\ \isavar{s}{\isacharparenright}{\kern0pt}\ {\isacharparenleft}{\kern0pt}\isavar{t}\ \isactrlbold {\isasymcdot}\ \isavar{u}{\isacharparenright}{\kern0pt}\ {\isasymlbrace}\isaconst{True}{\isasymrbrace}}%
}%
\SNIP{Hybrids-Paper-Statements:thm:rko-appLam+1-0}{%
\isakeywordONE{thm}\isamarkupfalse%
\ rko{\isacharunderscore}{\kern0pt}appLam%
\isanewline%
}%
\SNIP{Hybrids-Paper-Statements:thm:rko-appLam+1-1}{%
\isa{{\isasymlbrakk}\isaconst{sri{\isacharunderscore}{\kern0pt}host}\ \isavar{slt}\ \isavar{sR}\ \isavar{E}\ \isavar{ar}\ \isavar{lv}\ \isavar{ante}\ \isavar{X}{\isacharsemicolon}{\kern0pt}\ \isaconst{sri{\isacharunderscore}{\kern0pt}host{\isachardot}{\kern0pt}rkh}\ \isavar{E}\ \isavar{ar}\ \isavar{lv}\ \isavar{ante}\ \isavar{X}\ \isavar{bnd}\ \isavar{L}\ \isavar{Kp}\ \isavar{s}\ \isavar{t}\ {\isacharparenleft}{\kern0pt}\isaconst{rkhR}\ {\isacharparenleft}{\kern0pt}\isaconst{rhLam}\ \isavar{b}{\isacharparenright}{\kern0pt}{\isacharparenright}{\kern0pt}{\isacharsemicolon}{\kern0pt}\ \isaconst{sri{\isacharunderscore}{\kern0pt}host{\isachardot}{\kern0pt}rko}\ \isavar{E}\ \isavar{ar}\ \isavar{lv}\ \isavar{ante}\ \isavar{X}\ \isavar{bnd}\ \isavar{L}\ \isavar{Kp}\ \isavar{s}\ {\isacharparenleft}{\kern0pt}\isaconst{bsub}\ \isavar{u}\ \isavar{b}{\isacharparenright}{\kern0pt}\ \isavar{r}{\isasymrbrakk}\ {\isasymLongrightarrow}\ \isaconst{sri{\isacharunderscore}{\kern0pt}host{\isachardot}{\kern0pt}rko}\ \isavar{E}\ \isavar{ar}\ \isavar{lv}\ \isavar{ante}\ \isavar{X}\ \isavar{bnd}\ \isavar{L}\ \isavar{Kp}\ {\isacharparenleft}{\kern0pt}\isaconst{Suc}\ \isavar{s}{\isacharparenright}{\kern0pt}\ {\isacharparenleft}{\kern0pt}\isavar{t}\ \isactrlbold {\isasymcdot}\ \isavar{u}{\isacharparenright}{\kern0pt}\ \isavar{r}}%
}%
\SNIP{Hybrids-Paper-Statements:thm:rko-appR0+1-0}{%
\isakeywordONE{thm}\isamarkupfalse%
\ rko{\isacharunderscore}{\kern0pt}appR{\isadigit{0}}%
\isanewline%
}%
\SNIP{Hybrids-Paper-Statements:thm:rko-appR0+1-1}{%
\isa{{\isasymlbrakk}\isaconst{sri{\isacharunderscore}{\kern0pt}host}\ \isavar{slt}\ \isavar{sR}\ \isavar{E}\ \isavar{ar}\ \isavar{lv}\ \isavar{ante}\ \isavar{X}{\isacharsemicolon}{\kern0pt}\ \isaconst{sri{\isacharunderscore}{\kern0pt}host{\isachardot}{\kern0pt}rkh}\ \isavar{E}\ \isavar{ar}\ \isavar{lv}\ \isavar{ante}\ \isavar{X}\ \isavar{bnd}\ \isavar{L}\ \isavar{Kp}\ \isavar{s}\ \isavar{t}\ {\isacharparenleft}{\kern0pt}\isaconst{rkhR}\ {\isacharparenleft}{\kern0pt}\isaconst{rhR{\isadigit{2}}}\ \isavar{g}\ \isavar{h}{\isacharparenright}{\kern0pt}{\isacharparenright}{\kern0pt}{\isacharsemicolon}{\kern0pt}\ \isaconst{sri{\isacharunderscore}{\kern0pt}host{\isachardot}{\kern0pt}rko}\ \isavar{E}\ \isavar{ar}\ \isavar{lv}\ \isavar{ante}\ \isavar{X}\ \isavar{bnd}\ \isavar{L}\ \isavar{Kp}\ \isavar{s}\ \isavar{m}\ {\isadigit{0}}{\isacharsemicolon}{\kern0pt}\ \isaconst{sri{\isacharunderscore}{\kern0pt}host{\isachardot}{\kern0pt}rko}\ \isavar{E}\ \isavar{ar}\ \isavar{lv}\ \isavar{ante}\ \isavar{X}\ \isavar{bnd}\ \isavar{L}\ \isavar{Kp}\ \isavar{s}\ \isavar{g}\ \isavar{r}{\isasymrbrakk}\ {\isasymLongrightarrow}\ \isaconst{sri{\isacharunderscore}{\kern0pt}host{\isachardot}{\kern0pt}rko}\ \isavar{E}\ \isavar{ar}\ \isavar{lv}\ \isavar{ante}\ \isavar{X}\ \isavar{bnd}\ \isavar{L}\ \isavar{Kp}\ {\isacharparenleft}{\kern0pt}\isaconst{Suc}\ \isavar{s}{\isacharparenright}{\kern0pt}\ {\isacharparenleft}{\kern0pt}\isavar{t}\ \isactrlbold {\isasymcdot}\ \isavar{m}{\isacharparenright}{\kern0pt}\ \isavar{r}}%
}%
\SNIP{Hybrids-Paper-Statements:thm:rko-appRS+1-0}{%
\isakeywordONE{thm}\isamarkupfalse%
\ rko{\isacharunderscore}{\kern0pt}appRS%
\isanewline%
}%
\SNIP{Hybrids-Paper-Statements:thm:rko-appRS+1-1}{%
\isa{{\isasymlbrakk}\isaconst{sri{\isacharunderscore}{\kern0pt}host}\ \isavar{slt}\ \isavar{sR}\ \isavar{E}\ \isavar{ar}\ \isavar{lv}\ \isavar{ante}\ \isavar{X}{\isacharsemicolon}{\kern0pt}\ \isaconst{sri{\isacharunderscore}{\kern0pt}host{\isachardot}{\kern0pt}rkh}\ \isavar{E}\ \isavar{ar}\ \isavar{lv}\ \isavar{ante}\ \isavar{X}\ \isavar{bnd}\ \isavar{L}\ \isavar{Kp}\ \isavar{s}\ \isavar{t}\ {\isacharparenleft}{\kern0pt}\isaconst{rkhR}\ {\isacharparenleft}{\kern0pt}\isaconst{rhR{\isadigit{2}}}\ \isavar{g}\ \isavar{h}{\isacharparenright}{\kern0pt}{\isacharparenright}{\kern0pt}{\isacharsemicolon}{\kern0pt}\ \isaconst{sri{\isacharunderscore}{\kern0pt}host{\isachardot}{\kern0pt}rko}\ \isavar{E}\ \isavar{ar}\ \isavar{lv}\ \isavar{ante}\ \isavar{X}\ \isavar{bnd}\ \isavar{L}\ \isavar{Kp}\ \isavar{s}\ \isavar{m}\ {\isacharparenleft}{\kern0pt}\isaconst{Suc}\ \isavar{k}{\isacharparenright}{\kern0pt}{\isacharsemicolon}{\kern0pt}\ \isaconst{sri{\isacharunderscore}{\kern0pt}host{\isachardot}{\kern0pt}rko}\ \isavar{E}\ \isavar{ar}\ \isavar{lv}\ \isavar{ante}\ \isavar{X}\ \isavar{bnd}\ \isavar{L}\ \isavar{Kp}\ \isavar{s}\ {\isacharparenleft}{\kern0pt}\isavar{h}\ \isactrlbold {\isasymcdot}\ {\isacharparenleft}{\kern0pt}\isactrlbold n\isavar{k}{\isacharparenright}{\kern0pt}\ \isactrlbold {\isasymcdot}\ {\isacharparenleft}{\kern0pt}\isactrlbold R\ \isactrlbold {\isasymcdot}\ \isavar{g}\ \isactrlbold {\isasymcdot}\ \isavar{h}\ \isactrlbold {\isasymcdot}\ {\isacharparenleft}{\kern0pt}\isactrlbold n\isavar{k}{\isacharparenright}{\kern0pt}{\isacharparenright}{\kern0pt}{\isacharparenright}{\kern0pt}\ \isavar{r}{\isasymrbrakk}\ {\isasymLongrightarrow}\ \isaconst{sri{\isacharunderscore}{\kern0pt}host{\isachardot}{\kern0pt}rko}\ \isavar{E}\ \isavar{ar}\ \isavar{lv}\ \isavar{ante}\ \isavar{X}\ \isavar{bnd}\ \isavar{L}\ \isavar{Kp}\ {\isacharparenleft}{\kern0pt}\isaconst{Suc}\ \isavar{s}{\isacharparenright}{\kern0pt}\ {\isacharparenleft}{\kern0pt}\isavar{t}\ \isactrlbold {\isasymcdot}\ \isavar{m}{\isacharparenright}{\kern0pt}\ \isavar{r}}%
}%
\SNIP{Hybrids-Paper-Statements:thm:rko-app-inv+1-0}{%
\isakeywordONE{thm}\isamarkupfalse%
\ rko{\isacharunderscore}{\kern0pt}app{\isacharunderscore}{\kern0pt}inv%
\isanewline%
}%
\SNIP{Hybrids-Paper-Statements:thm:rko-app-inv+1-1}{%
\isa{{\isasymlbrakk}\isaconst{sri{\isacharunderscore}{\kern0pt}host}\ \isavar{slt}\ \isavar{sR}\ \isavar{E}\ \isavar{ar}\ \isavar{lv}\ \isavar{ante}\ \isavar{X}{\isacharsemicolon}{\kern0pt}\ \isaconst{sri{\isacharunderscore}{\kern0pt}host{\isachardot}{\kern0pt}rko}\ \isavar{E}\ \isavar{ar}\ \isavar{lv}\ \isavar{ante}\ \isavar{X}\ \isavar{bnd}\ \isavar{L}\ \isavar{Kp}\ \isavar{s}\ {\isacharparenleft}{\kern0pt}\isavar{t}\ \isactrlbold {\isasymcdot}\ \isavar{u}{\isacharparenright}{\kern0pt}\ \isavar{r}{\isasymrbrakk}\ {\isasymLongrightarrow}\ {\isasymexists}\isabound{s{\isacharprime}{\kern0pt}}{\isachardot}{\kern0pt}\ \isavar{s}\ {\isacharequal}{\kern0pt}\ \isaconst{Suc}\ \isabound{s{\isacharprime}{\kern0pt}}\ {\isasymand}\ {\isacharparenleft}{\kern0pt}{\isacharparenleft}{\kern0pt}{\isasymexists}\isabound{b}{\isachardot}{\kern0pt}\ \isaconst{sri{\isacharunderscore}{\kern0pt}host{\isachardot}{\kern0pt}rkh}\ \isavar{E}\ \isavar{ar}\ \isavar{lv}\ \isavar{ante}\ \isavar{X}\ \isavar{bnd}\ \isavar{L}\ \isavar{Kp}\ \isabound{s{\isacharprime}{\kern0pt}}\ \isavar{t}\ {\isacharparenleft}{\kern0pt}\isaconst{rkhR}\ {\isacharparenleft}{\kern0pt}\isaconst{rhLam}\ \isabound{b}{\isacharparenright}{\kern0pt}{\isacharparenright}{\kern0pt}\ {\isasymand}\ \isaconst{sri{\isacharunderscore}{\kern0pt}host{\isachardot}{\kern0pt}rko}\ \isavar{E}\ \isavar{ar}\ \isavar{lv}\ \isavar{ante}\ \isavar{X}\ \isavar{bnd}\ \isavar{L}\ \isavar{Kp}\ \isabound{s{\isacharprime}{\kern0pt}}\ {\isacharparenleft}{\kern0pt}\isaconst{bsub}\ \isavar{u}\ \isabound{b}{\isacharparenright}{\kern0pt}\ \isavar{r}{\isacharparenright}{\kern0pt}\ {\isasymor}\ {\isacharparenleft}{\kern0pt}{\isasymexists}\isabound{g}\ \isabound{h}{\isachardot}{\kern0pt}\ \isaconst{sri{\isacharunderscore}{\kern0pt}host{\isachardot}{\kern0pt}rkh}\ \isavar{E}\ \isavar{ar}\ \isavar{lv}\ \isavar{ante}\ \isavar{X}\ \isavar{bnd}\ \isavar{L}\ \isavar{Kp}\ \isabound{s{\isacharprime}{\kern0pt}}\ \isavar{t}\ {\isacharparenleft}{\kern0pt}\isaconst{rkhR}\ {\isacharparenleft}{\kern0pt}\isaconst{rhR{\isadigit{2}}}\ \isabound{g}\ \isabound{h}{\isacharparenright}{\kern0pt}{\isacharparenright}{\kern0pt}\ {\isasymand}\ \isaconst{sri{\isacharunderscore}{\kern0pt}host{\isachardot}{\kern0pt}rko}\ \isavar{E}\ \isavar{ar}\ \isavar{lv}\ \isavar{ante}\ \isavar{X}\ \isavar{bnd}\ \isavar{L}\ \isavar{Kp}\ \isabound{s{\isacharprime}{\kern0pt}}\ \isavar{u}\ {\isadigit{0}}\ {\isasymand}\ \isaconst{sri{\isacharunderscore}{\kern0pt}host{\isachardot}{\kern0pt}rko}\ \isavar{E}\ \isavar{ar}\ \isavar{lv}\ \isavar{ante}\ \isavar{X}\ \isavar{bnd}\ \isavar{L}\ \isavar{Kp}\ \isabound{s{\isacharprime}{\kern0pt}}\ \isabound{g}\ \isavar{r}{\isacharparenright}{\kern0pt}\ {\isasymor}\ {\isacharparenleft}{\kern0pt}{\isasymexists}\isabound{g}\ \isabound{h}\ \isabound{k}{\isachardot}{\kern0pt}\ \isaconst{sri{\isacharunderscore}{\kern0pt}host{\isachardot}{\kern0pt}rkh}\ \isavar{E}\ \isavar{ar}\ \isavar{lv}\ \isavar{ante}\ \isavar{X}\ \isavar{bnd}\ \isavar{L}\ \isavar{Kp}\ \isabound{s{\isacharprime}{\kern0pt}}\ \isavar{t}\ {\isacharparenleft}{\kern0pt}\isaconst{rkhR}\ {\isacharparenleft}{\kern0pt}\isaconst{rhR{\isadigit{2}}}\ \isabound{g}\ \isabound{h}{\isacharparenright}{\kern0pt}{\isacharparenright}{\kern0pt}\ {\isasymand}\ \isaconst{sri{\isacharunderscore}{\kern0pt}host{\isachardot}{\kern0pt}rko}\ \isavar{E}\ \isavar{ar}\ \isavar{lv}\ \isavar{ante}\ \isavar{X}\ \isavar{bnd}\ \isavar{L}\ \isavar{Kp}\ \isabound{s{\isacharprime}{\kern0pt}}\ \isavar{u}\ {\isacharparenleft}{\kern0pt}\isaconst{Suc}\ \isabound{k}{\isacharparenright}{\kern0pt}\ {\isasymand}\ \isaconst{sri{\isacharunderscore}{\kern0pt}host{\isachardot}{\kern0pt}rko}\ \isavar{E}\ \isavar{ar}\ \isavar{lv}\ \isavar{ante}\ \isavar{X}\ \isavar{bnd}\ \isavar{L}\ \isavar{Kp}\ \isabound{s{\isacharprime}{\kern0pt}}\ {\isacharparenleft}{\kern0pt}\isabound{h}\ \isactrlbold {\isasymcdot}\ {\isacharparenleft}{\kern0pt}\isactrlbold n\isabound{k}{\isacharparenright}{\kern0pt}\ \isactrlbold {\isasymcdot}\ {\isacharparenleft}{\kern0pt}\isactrlbold R\ \isactrlbold {\isasymcdot}\ \isabound{g}\ \isactrlbold {\isasymcdot}\ \isabound{h}\ \isactrlbold {\isasymcdot}\ {\isacharparenleft}{\kern0pt}\isactrlbold n\isabound{k}{\isacharparenright}{\kern0pt}{\isacharparenright}{\kern0pt}{\isacharparenright}{\kern0pt}\ \isavar{r}{\isacharparenright}{\kern0pt}\ {\isasymor}\ \isaconst{sri{\isacharunderscore}{\kern0pt}host{\isachardot}{\kern0pt}rkh}\ \isavar{E}\ \isavar{ar}\ \isavar{lv}\ \isavar{ante}\ \isavar{X}\ \isavar{bnd}\ \isavar{L}\ \isavar{Kp}\ \isabound{s{\isacharprime}{\kern0pt}}\ \isavar{t}\ {\isacharparenleft}{\kern0pt}\isaconst{rkhR}\ \isaconst{rhA}{\isacharparenright}{\kern0pt}\ {\isasymand}\ \isavar{r}\ {\isacharequal}{\kern0pt}\ {\isasymlbrace}\isaconst{True}{\isasymrbrace}\ {\isasymand}\ {\isacharparenleft}{\kern0pt}{\isasymexists}\isabound{P}{\isachardot}{\kern0pt}\ {\isasymlbrace}\isabound{P}{\isasymrbrace}\ {\isasymle}\ \isabound{s{\isacharprime}{\kern0pt}}\ {\isasymand}\ \isaconst{prf{\isacharunderscore}{\kern0pt}derives{\isachardot}{\kern0pt}proves}\ {\isacharparenleft}{\kern0pt}\isaconst{sri{\isacharunderscore}{\kern0pt}host{\isachardot}{\kern0pt}sri{\isacharunderscore}{\kern0pt}derives}\ \isavar{E}\ \isavar{ar}\ \isavar{ante}\ \isavar{X}\ \isavar{bnd}{\isacharparenright}{\kern0pt}\ \isabound{P}\ {\isacharbraceleft}{\kern0pt}{\isacharbar}{\kern0pt}\isactrlbold v\isactrlsub {\isadigit{0}}\ \isactrlbold N{\isacharbar}{\kern0pt}{\isacharbraceright}{\kern0pt}\ {\isacharparenleft}{\kern0pt}{\isacharparenleft}{\kern0pt}{\isasymupharpoonleft}\isavar{u}{\isacharparenright}{\kern0pt}\ \isactrlbold {\isasymcdot}\ \isactrlbold v\isactrlsub {\isadigit{0}}{\isacharparenright}{\kern0pt}{\isacharparenright}{\kern0pt}\ {\isasymand}\ {\isacharparenleft}{\kern0pt}{\isasymforall}\isabound{n}{\isachardot}{\kern0pt}\ {\isasymexists}\isabound{sn}{\isachardot}{\kern0pt}\ \isaconst{sri{\isacharunderscore}{\kern0pt}host{\isachardot}{\kern0pt}rko}\ \isavar{E}\ \isavar{ar}\ \isavar{lv}\ \isavar{ante}\ \isavar{X}\ \isavar{bnd}\ \isavar{L}\ \isavar{Kp}\ \isabound{sn}\ {\isacharparenleft}{\kern0pt}\isavar{u}\ \isactrlbold {\isasymcdot}\ {\isacharparenleft}{\kern0pt}\isactrlbold n\isabound{n}{\isacharparenright}{\kern0pt}{\isacharparenright}{\kern0pt}\ {\isasymlbrace}\isaconst{True}{\isasymrbrace}{\isacharparenright}{\kern0pt}\ {\isasymor}\ \isaconst{sri{\isacharunderscore}{\kern0pt}host{\isachardot}{\kern0pt}rkh}\ \isavar{E}\ \isavar{ar}\ \isavar{lv}\ \isavar{ante}\ \isavar{X}\ \isavar{bnd}\ \isavar{L}\ \isavar{Kp}\ \isabound{s{\isacharprime}{\kern0pt}}\ \isavar{t}\ {\isacharparenleft}{\kern0pt}\isaconst{rkhR}\ \isaconst{rhA}{\isacharparenright}{\kern0pt}\ {\isasymand}\ \isavar{r}\ {\isacharequal}{\kern0pt}\ {\isasymlbrace}\isaconst{False}{\isasymrbrace}\ {\isasymand}\ {\isacharparenleft}{\kern0pt}{\isasymexists}\isabound{i}\ \isabound{P}\ \isabound{si}{\isachardot}{\kern0pt}\ {\isasymlbrace}\isabound{P}{\isasymrbrace}\ {\isasymle}\ \isabound{s{\isacharprime}{\kern0pt}}\ {\isasymand}\ \isaconst{prf{\isacharunderscore}{\kern0pt}derives{\isachardot}{\kern0pt}proves}\ {\isacharparenleft}{\kern0pt}\isaconst{sri{\isacharunderscore}{\kern0pt}host{\isachardot}{\kern0pt}sri{\isacharunderscore}{\kern0pt}derives}\ \isavar{E}\ \isavar{ar}\ \isavar{ante}\ \isavar{X}\ \isavar{bnd}{\isacharparenright}{\kern0pt}\ \isabound{P}\ {\isasymemptyset}\ {\isacharparenleft}{\kern0pt}\isactrlbold {\isasymnot}\isavar{u}\ \isactrlbold {\isasymcdot}\ {\isacharparenleft}{\kern0pt}\isactrlbold n\isabound{i}{\isacharparenright}{\kern0pt}{\isacharparenright}{\kern0pt}\ {\isasymand}\ \isaconst{sri{\isacharunderscore}{\kern0pt}host{\isachardot}{\kern0pt}rko}\ \isavar{E}\ \isavar{ar}\ \isavar{lv}\ \isavar{ante}\ \isavar{X}\ \isavar{bnd}\ \isavar{L}\ \isavar{Kp}\ \isabound{si}\ {\isacharparenleft}{\kern0pt}\isavar{u}\ \isactrlbold {\isasymcdot}\ {\isacharparenleft}{\kern0pt}\isactrlbold n\isabound{i}{\isacharparenright}{\kern0pt}{\isacharparenright}{\kern0pt}\ {\isasymlbrace}\isaconst{False}{\isasymrbrace}{\isacharparenright}{\kern0pt}\ {\isasymor}\ {\isacharparenleft}{\kern0pt}{\isasymexists}\isabound{k}\ \isabound{ts}\ \isabound{ns}\ \isabound{P}{\isachardot}{\kern0pt}\ \isaconst{sri{\isacharunderscore}{\kern0pt}host{\isachardot}{\kern0pt}rkh}\ \isavar{E}\ \isavar{ar}\ \isavar{lv}\ \isavar{ante}\ \isavar{X}\ \isavar{bnd}\ \isavar{L}\ \isavar{Kp}\ \isabound{s{\isacharprime}{\kern0pt}}\ \isavar{t}\ {\isacharparenleft}{\kern0pt}\isaconst{rkhI}\ \isabound{k}\ \isabound{ts}{\isacharparenright}{\kern0pt}\ {\isasymand}\ \isaconst{length}\ \isabound{ts}\ {\isacharequal}{\kern0pt}\ \isavar{ar}\ \isabound{k}\ {\isasymand}\ \isaconst{length}\ \isabound{ns}\ {\isacharequal}{\kern0pt}\ \isavar{ar}\ \isabound{k}\ {\isasymand}\ {\isacharparenleft}{\kern0pt}{\isasymforall}\isabound{i}{\isacharless}{\kern0pt}\isavar{ar}\ \isabound{k}{\isachardot}{\kern0pt}\ \isaconst{sri{\isacharunderscore}{\kern0pt}host{\isachardot}{\kern0pt}rko}\ \isavar{E}\ \isavar{ar}\ \isavar{lv}\ \isavar{ante}\ \isavar{X}\ \isavar{bnd}\ \isavar{L}\ \isavar{Kp}\ \isabound{s{\isacharprime}{\kern0pt}}\ {\isacharparenleft}{\kern0pt}\isabound{ts}\ {\isacharbang}{\kern0pt}\ \isabound{i}{\isacharparenright}{\kern0pt}\ {\isacharparenleft}{\kern0pt}\isabound{ns}\ {\isacharbang}{\kern0pt}\ \isabound{i}{\isacharparenright}{\kern0pt}{\isacharparenright}{\kern0pt}\ {\isasymand}\ {\isasymlbrace}\isabound{P}{\isasymrbrace}\ {\isasymle}\ \isabound{s{\isacharprime}{\kern0pt}}\ {\isasymand}\ \isaconst{prf{\isacharunderscore}{\kern0pt}derives{\isachardot}{\kern0pt}proves}\ {\isacharparenleft}{\kern0pt}\isaconst{sri{\isacharunderscore}{\kern0pt}host{\isachardot}{\kern0pt}sri{\isacharunderscore}{\kern0pt}derives}\ \isavar{E}\ \isavar{ar}\ \isavar{ante}\ \isavar{X}\ \isavar{bnd}{\isacharparenright}{\kern0pt}\ \isabound{P}\ {\isacharbraceleft}{\kern0pt}{\isacharbar}{\kern0pt}\isavar{ante}\ \isabound{k}\ {\isacharparenleft}{\kern0pt}\isaconst{map}\ \isaconst{trm{\isacharunderscore}{\kern0pt}num}\ \isabound{ns}{\isacharparenright}{\kern0pt}{\isacharbar}{\kern0pt}{\isacharbraceright}{\kern0pt}\ \isavar{u}\ {\isasymand}\ {\isacharparenleft}{\kern0pt}\isavar{L}\ {\isacharparenleft}{\kern0pt}\isavar{lv}\ \isabound{k}{\isacharparenright}{\kern0pt}\ {\isacharparenleft}{\kern0pt}\isavar{ante}\ \isabound{k}\ {\isacharparenleft}{\kern0pt}\isaconst{map}\ \isaconst{trm{\isacharunderscore}{\kern0pt}num}\ \isabound{ns}{\isacharparenright}{\kern0pt}{\isacharparenright}{\kern0pt}\ {\isasymlongrightarrow}\ {\isacharparenleft}{\kern0pt}{\isasymexists}\isabound{s{\isacharprime}{\kern0pt}{\isacharprime}{\kern0pt}}{\isachardot}{\kern0pt}\ \isaconst{sri{\isacharunderscore}{\kern0pt}host{\isachardot}{\kern0pt}rko}\ \isavar{E}\ \isavar{ar}\ \isavar{lv}\ \isavar{ante}\ \isavar{X}\ \isavar{bnd}\ \isavar{L}\ \isavar{Kp}\ \isabound{s{\isacharprime}{\kern0pt}{\isacharprime}{\kern0pt}}\ \isavar{u}\ {\isasymlbrace}\isaconst{True}{\isasymrbrace}{\isacharparenright}{\kern0pt}{\isacharparenright}{\kern0pt}\ {\isasymand}\ \isavar{r}\ {\isacharequal}{\kern0pt}\ {\isasymlbrace}\isaconst{True}{\isasymrbrace}{\isacharparenright}{\kern0pt}{\isacharparenright}{\kern0pt}}%
}%
\SNIP{Hybrids-Paper-Statements:thm:rko-beta-app-inv+1-0}{%
\isakeywordONE{thm}\isamarkupfalse%
\ rko{\isacharunderscore}{\kern0pt}beta{\isacharunderscore}{\kern0pt}app{\isacharunderscore}{\kern0pt}inv%
\isanewline%
}%
\SNIP{Hybrids-Paper-Statements:thm:rko-beta-app-inv+1-1}{%
\isa{{\isasymlbrakk}\isaconst{sri{\isacharunderscore}{\kern0pt}host}\ \isavar{slt}\ \isavar{sR}\ \isavar{E}\ \isavar{ar}\ \isavar{lv}\ \isavar{ante}\ \isavar{X}{\isacharsemicolon}{\kern0pt}\ \isaconst{sri{\isacharunderscore}{\kern0pt}host{\isachardot}{\kern0pt}rko}\ \isavar{E}\ \isavar{ar}\ \isavar{lv}\ \isavar{ante}\ \isavar{X}\ \isavar{bnd}\ \isavar{L}\ \isavar{Kp}\ \isavar{s}\ {\isacharparenleft}{\kern0pt}{\isacharparenleft}{\kern0pt}\isactrlbold {\isasymlambda}\isavar{b}{\isacharparenright}{\kern0pt}\ \isactrlbold {\isasymcdot}\ \isavar{u}{\isacharparenright}{\kern0pt}\ \isavar{r}{\isacharsemicolon}{\kern0pt}\ {\isasymAnd}\isabound{s{\isacharprime}{\kern0pt}}{\isachardot}{\kern0pt}\ {\isasymlbrakk}\isavar{s}\ {\isacharequal}{\kern0pt}\ \isaconst{Suc}\ \isabound{s{\isacharprime}{\kern0pt}}{\isacharsemicolon}{\kern0pt}\ \isaconst{sri{\isacharunderscore}{\kern0pt}host{\isachardot}{\kern0pt}rko}\ \isavar{E}\ \isavar{ar}\ \isavar{lv}\ \isavar{ante}\ \isavar{X}\ \isavar{bnd}\ \isavar{L}\ \isavar{Kp}\ \isabound{s{\isacharprime}{\kern0pt}}\ {\isacharparenleft}{\kern0pt}\isaconst{bsub}\ \isavar{u}\ \isavar{b}{\isacharparenright}{\kern0pt}\ \isavar{r}{\isasymrbrakk}\ {\isasymLongrightarrow}\ \isavar{thesis}{\isasymrbrakk}\ {\isasymLongrightarrow}\ \isavar{thesis}}%
}%
\SNIP{Hybrids-Paper-Statements:thm:rko-bot+1-0}{%
\isakeywordONE{thm}\isamarkupfalse%
\ rko{\isacharunderscore}{\kern0pt}bot%
\isanewline%
}%
\SNIP{Hybrids-Paper-Statements:thm:rko-bot+1-1}{%
\isa{\isaconst{sri{\isacharunderscore}{\kern0pt}host}\ \isavar{slt}\ \isavar{sR}\ \isavar{E}\ \isavar{ar}\ \isavar{lv}\ \isavar{ante}\ \isavar{X}\ {\isasymLongrightarrow}\ \isaconst{sri{\isacharunderscore}{\kern0pt}host{\isachardot}{\kern0pt}rko}\ \isavar{E}\ \isavar{ar}\ \isavar{lv}\ \isavar{ante}\ \isavar{X}\ \isavar{bnd}\ \isavar{L}\ \isavar{Kp}\ \isavar{s}\ \isactrlbold {\isasymbottom}\ \isavar{r}\ {\isacharequal}{\kern0pt}\ \isaconst{False}}%
}%
\SNIP{Hybrids-Paper-Statements:thm:rko-c+1-0}{%
\isakeywordONE{thm}\isamarkupfalse%
\ rko{\isacharunderscore}{\kern0pt}c%
\isanewline%
}%
\SNIP{Hybrids-Paper-Statements:thm:rko-c+1-1}{%
\isa{{\isasymlbrakk}\isaconst{sri{\isacharunderscore}{\kern0pt}host}\ \isavar{slt}\ \isavar{sR}\ \isavar{E}\ \isavar{ar}\ \isavar{lv}\ \isavar{ante}\ \isavar{X}{\isacharsemicolon}{\kern0pt}\ \isavar{k}\ {\isasymin}\ \isavar{E}{\isasymrbrakk}\ {\isasymLongrightarrow}\ \isaconst{sri{\isacharunderscore}{\kern0pt}host{\isachardot}{\kern0pt}rko}\ \isavar{E}\ \isavar{ar}\ \isavar{lv}\ \isavar{ante}\ \isavar{X}\ \isavar{bnd}\ \isavar{L}\ \isavar{Kp}\ \isavar{s}\ {\isacharparenleft}{\kern0pt}\isaconst{sri{\isacharunderscore}{\kern0pt}c}\ \isavar{k}{\isacharparenright}{\kern0pt}\ \isavar{r}\ {\isacharequal}{\kern0pt}\ \isaconst{False}}%
}%
\SNIP{Hybrids-Paper-Statements:thm:rko-eq-inv+1-0}{%
\isakeywordONE{thm}\isamarkupfalse%
\ rko{\isacharunderscore}{\kern0pt}eq{\isacharunderscore}{\kern0pt}inv%
\isanewline%
}%
\SNIP{Hybrids-Paper-Statements:thm:rko-eq-inv+1-1}{%
\isa{{\isasymlbrakk}\isaconst{sri{\isacharunderscore}{\kern0pt}host}\ \isavar{slt}\ \isavar{sR}\ \isavar{E}\ \isavar{ar}\ \isavar{lv}\ \isavar{ante}\ \isavar{X}{\isacharsemicolon}{\kern0pt}\ \isaconst{sri{\isacharunderscore}{\kern0pt}host{\isachardot}{\kern0pt}rko}\ \isavar{E}\ \isavar{ar}\ \isavar{lv}\ \isavar{ante}\ \isavar{X}\ \isavar{bnd}\ \isavar{L}\ \isavar{Kp}\ \isavar{s}\ {\isacharparenleft}{\kern0pt}\isavar{a}\ \isactrlbold {\isacharequal}{\kern0pt}\ \isavar{b}{\isacharparenright}{\kern0pt}\ \isavar{r}{\isasymrbrakk}\ {\isasymLongrightarrow}\ {\isasymexists}\isabound{s{\isacharprime}{\kern0pt}}\ \isabound{na}\ \isabound{nb}{\isachardot}{\kern0pt}\ \isavar{s}\ {\isacharequal}{\kern0pt}\ \isaconst{Suc}\ \isabound{s{\isacharprime}{\kern0pt}}\ {\isasymand}\ \isaconst{sri{\isacharunderscore}{\kern0pt}host{\isachardot}{\kern0pt}rko}\ \isavar{E}\ \isavar{ar}\ \isavar{lv}\ \isavar{ante}\ \isavar{X}\ \isavar{bnd}\ \isavar{L}\ \isavar{Kp}\ \isabound{s{\isacharprime}{\kern0pt}}\ \isavar{a}\ \isabound{na}\ {\isasymand}\ \isaconst{sri{\isacharunderscore}{\kern0pt}host{\isachardot}{\kern0pt}rko}\ \isavar{E}\ \isavar{ar}\ \isavar{lv}\ \isavar{ante}\ \isavar{X}\ \isavar{bnd}\ \isavar{L}\ \isavar{Kp}\ \isabound{s{\isacharprime}{\kern0pt}}\ \isavar{b}\ \isabound{nb}\ {\isasymand}\ \isavar{r}\ {\isacharequal}{\kern0pt}\ {\isasymlbrace}\isabound{na}\ {\isacharequal}{\kern0pt}\ \isabound{nb}{\isasymrbrace}}%
}%
\SNIP{Hybrids-Paper-Statements:thm:rko-lift-stable+1-0}{%
\isakeywordONE{thm}\isamarkupfalse%
\ rko{\isacharunderscore}{\kern0pt}lift{\isacharunderscore}{\kern0pt}stable%
\isanewline%
}%
\SNIP{Hybrids-Paper-Statements:thm:rko-lift-stable+1-1}{%
\isa{{\isasymlbrakk}\isaconst{sri{\isacharunderscore}{\kern0pt}host}\ \isavar{slt}\ \isavar{sR}\ \isavar{E}\ \isavar{ar}\ \isavar{lv}\ \isavar{ante}\ \isavar{X}{\isacharsemicolon}{\kern0pt}\ \isaconst{sri{\isacharunderscore}{\kern0pt}host{\isachardot}{\kern0pt}rko}\ \isavar{E}\ \isavar{ar}\ \isavar{lv}\ \isavar{ante}\ \isavar{X}\ \isavar{bnd}\ \isavar{L}\ \isavar{Kp}\ \isavar{s}\ \isavar{Y}\ \isavar{n}{\isasymrbrakk}\ {\isasymLongrightarrow}\ {\isasymexists}\isabound{s{\isadigit{2}}}{\isachardot}{\kern0pt}\ \isaconst{sri{\isacharunderscore}{\kern0pt}host{\isachardot}{\kern0pt}rko}\ \isavar{E}\ \isavar{ar}\ \isavar{lv}\ \isavar{ante}\ \isavar{X}\ \isavar{bnd}\ \isavar{L}\ \isavar{Kp}\ \isabound{s{\isadigit{2}}}\ {\isacharparenleft}{\kern0pt}\isaconst{trm{\isacharunderscore}{\kern0pt}lift}\ \isavar{v}\ \isavar{k}\ \isavar{Y}{\isacharparenright}{\kern0pt}\ \isavar{n}}%
}%
\SNIP{Hybrids-Paper-Statements:thm:rko-mono+1-0}{%
\isakeywordONE{thm}\isamarkupfalse%
\ rko{\isacharunderscore}{\kern0pt}mono%
\isanewline%
}%
\SNIP{Hybrids-Paper-Statements:thm:rko-mono+1-1}{%
\isa{{\isasymlbrakk}\isaconst{sri{\isacharunderscore}{\kern0pt}host}\ \isavar{slt}\ \isavar{sR}\ \isavar{E}\ \isavar{ar}\ \isavar{lv}\ \isavar{ante}\ \isavar{X}{\isacharsemicolon}{\kern0pt}\ \isaconst{sri{\isacharunderscore}{\kern0pt}host{\isachardot}{\kern0pt}rko}\ \isavar{E}\ \isavar{ar}\ \isavar{lv}\ \isavar{ante}\ \isavar{X}\ \isavar{bnd}\ \isavar{L}\ \isavar{Kp}\ \isavar{s}\ \isavar{t}\ \isavar{r}{\isacharsemicolon}{\kern0pt}\ \isavar{s}\ {\isasymle}\ \isavar{s{\isacharprime}{\kern0pt}}{\isasymrbrakk}\ {\isasymLongrightarrow}\ \isaconst{sri{\isacharunderscore}{\kern0pt}host{\isachardot}{\kern0pt}rko}\ \isavar{E}\ \isavar{ar}\ \isavar{lv}\ \isavar{ante}\ \isavar{X}\ \isavar{bnd}\ \isavar{L}\ \isavar{Kp}\ \isavar{s{\isacharprime}{\kern0pt}}\ \isavar{t}\ \isavar{r}}%
}%
\SNIP{Hybrids-Paper-Statements:thm:rko-not-inv+1-0}{%
\isakeywordONE{thm}\isamarkupfalse%
\ rko{\isacharunderscore}{\kern0pt}not{\isacharunderscore}{\kern0pt}inv%
\isanewline%
}%
\SNIP{Hybrids-Paper-Statements:thm:rko-not-inv+1-1}{%
\isa{{\isasymlbrakk}\isaconst{sri{\isacharunderscore}{\kern0pt}host}\ \isavar{slt}\ \isavar{sR}\ \isavar{E}\ \isavar{ar}\ \isavar{lv}\ \isavar{ante}\ \isavar{X}{\isacharsemicolon}{\kern0pt}\ \isaconst{sri{\isacharunderscore}{\kern0pt}host{\isachardot}{\kern0pt}rko}\ \isavar{E}\ \isavar{ar}\ \isavar{lv}\ \isavar{ante}\ \isavar{X}\ \isavar{bnd}\ \isavar{L}\ \isavar{Kp}\ \isavar{s}\ {\isacharparenleft}{\kern0pt}\isactrlbold {\isasymnot}\isavar{a}{\isacharparenright}{\kern0pt}\ \isavar{r}{\isasymrbrakk}\ {\isasymLongrightarrow}\ {\isasymexists}\isabound{s{\isacharprime}{\kern0pt}}\ \isabound{b}{\isachardot}{\kern0pt}\ \isavar{s}\ {\isacharequal}{\kern0pt}\ \isaconst{Suc}\ \isabound{s{\isacharprime}{\kern0pt}}\ {\isasymand}\ \isaconst{sri{\isacharunderscore}{\kern0pt}host{\isachardot}{\kern0pt}rko}\ \isavar{E}\ \isavar{ar}\ \isavar{lv}\ \isavar{ante}\ \isavar{X}\ \isavar{bnd}\ \isavar{L}\ \isavar{Kp}\ \isabound{s{\isacharprime}{\kern0pt}}\ \isavar{a}\ {\isasymlbrace}\isabound{b}{\isasymrbrace}\ {\isasymand}\ \isavar{r}\ {\isacharequal}{\kern0pt}\ {\isasymlbrace}{\isasymnot}\ \isabound{b}{\isasymrbrace}}%
}%
\SNIP{Hybrids-Paper-Statements:thm:rko-numI+1-0}{%
\isakeywordONE{thm}\isamarkupfalse%
\ rko{\isacharunderscore}{\kern0pt}numI%
\isanewline%
}%
\SNIP{Hybrids-Paper-Statements:thm:rko-numI+1-1}{%
\isa{\isaconst{sri{\isacharunderscore}{\kern0pt}host}\ \isavar{slt}\ \isavar{sR}\ \isavar{E}\ \isavar{ar}\ \isavar{lv}\ \isavar{ante}\ \isavar{X}\ {\isasymLongrightarrow}\ \isaconst{sri{\isacharunderscore}{\kern0pt}host{\isachardot}{\kern0pt}rko}\ \isavar{E}\ \isavar{ar}\ \isavar{lv}\ \isavar{ante}\ \isavar{X}\ \isavar{bnd}\ \isavar{L}\ \isavar{Kp}\ {\isacharparenleft}{\kern0pt}\isaconst{Suc}\ \isavar{k}{\isacharparenright}{\kern0pt}\ {\isacharparenleft}{\kern0pt}\isactrlbold n\isavar{k}{\isacharparenright}{\kern0pt}\ \isavar{k}}%
}%
\SNIP{Hybrids-Paper-Statements:thm:rko-num-inv+1-0}{%
\isakeywordONE{thm}\isamarkupfalse%
\ rko{\isacharunderscore}{\kern0pt}num{\isacharunderscore}{\kern0pt}inv%
\isanewline%
}%
\SNIP{Hybrids-Paper-Statements:thm:rko-num-inv+1-1}{%
\isa{{\isasymlbrakk}\isaconst{sri{\isacharunderscore}{\kern0pt}host}\ \isavar{slt}\ \isavar{sR}\ \isavar{E}\ \isavar{ar}\ \isavar{lv}\ \isavar{ante}\ \isavar{X}{\isacharsemicolon}{\kern0pt}\ \isaconst{sri{\isacharunderscore}{\kern0pt}host{\isachardot}{\kern0pt}rko}\ \isavar{E}\ \isavar{ar}\ \isavar{lv}\ \isavar{ante}\ \isavar{X}\ \isavar{bnd}\ \isavar{L}\ \isavar{Kp}\ \isavar{s}\ {\isacharparenleft}{\kern0pt}\isactrlbold n\isavar{k}{\isacharparenright}{\kern0pt}\ \isavar{r}{\isasymrbrakk}\ {\isasymLongrightarrow}\ \isavar{r}\ {\isacharequal}{\kern0pt}\ \isavar{k}}%
}%
\SNIP{Hybrids-Paper-Statements:thm:rko-orF+1-0}{%
\isakeywordONE{thm}\isamarkupfalse%
\ rko{\isacharunderscore}{\kern0pt}orF%
\isanewline%
}%
\SNIP{Hybrids-Paper-Statements:thm:rko-orF+1-1}{%
\isa{{\isasymlbrakk}\isaconst{sri{\isacharunderscore}{\kern0pt}host}\ \isavar{slt}\ \isavar{sR}\ \isavar{E}\ \isavar{ar}\ \isavar{lv}\ \isavar{ante}\ \isavar{X}{\isacharsemicolon}{\kern0pt}\ \isaconst{sri{\isacharunderscore}{\kern0pt}host{\isachardot}{\kern0pt}rko}\ \isavar{E}\ \isavar{ar}\ \isavar{lv}\ \isavar{ante}\ \isavar{X}\ \isavar{bnd}\ \isavar{L}\ \isavar{Kp}\ \isavar{s}\ \isavar{a}\ {\isasymlbrace}\isaconst{False}{\isasymrbrace}{\isacharsemicolon}{\kern0pt}\ \isaconst{sri{\isacharunderscore}{\kern0pt}host{\isachardot}{\kern0pt}rko}\ \isavar{E}\ \isavar{ar}\ \isavar{lv}\ \isavar{ante}\ \isavar{X}\ \isavar{bnd}\ \isavar{L}\ \isavar{Kp}\ \isavar{s}\ \isavar{b}\ {\isasymlbrace}\isaconst{False}{\isasymrbrace}{\isasymrbrakk}\ {\isasymLongrightarrow}\ \isaconst{sri{\isacharunderscore}{\kern0pt}host{\isachardot}{\kern0pt}rko}\ \isavar{E}\ \isavar{ar}\ \isavar{lv}\ \isavar{ante}\ \isavar{X}\ \isavar{bnd}\ \isavar{L}\ \isavar{Kp}\ {\isacharparenleft}{\kern0pt}\isaconst{Suc}\ \isavar{s}{\isacharparenright}{\kern0pt}\ {\isacharparenleft}{\kern0pt}\isavar{a}\ \isactrlbold {\isasymor}\ \isavar{b}{\isacharparenright}{\kern0pt}\ {\isasymlbrace}\isaconst{False}{\isasymrbrace}}%
}%
\SNIP{Hybrids-Paper-Statements:thm:rko-or-inv+1-0}{%
\isakeywordONE{thm}\isamarkupfalse%
\ rko{\isacharunderscore}{\kern0pt}or{\isacharunderscore}{\kern0pt}inv%
\isanewline%
}%
\SNIP{Hybrids-Paper-Statements:thm:rko-or-inv+1-1}{%
\isa{{\isasymlbrakk}\isaconst{sri{\isacharunderscore}{\kern0pt}host}\ \isavar{slt}\ \isavar{sR}\ \isavar{E}\ \isavar{ar}\ \isavar{lv}\ \isavar{ante}\ \isavar{X}{\isacharsemicolon}{\kern0pt}\ \isaconst{sri{\isacharunderscore}{\kern0pt}host{\isachardot}{\kern0pt}rko}\ \isavar{E}\ \isavar{ar}\ \isavar{lv}\ \isavar{ante}\ \isavar{X}\ \isavar{bnd}\ \isavar{L}\ \isavar{Kp}\ \isavar{s}\ {\isacharparenleft}{\kern0pt}\isavar{a}\ \isactrlbold {\isasymor}\ \isavar{b}{\isacharparenright}{\kern0pt}\ \isavar{r}{\isasymrbrakk}\ {\isasymLongrightarrow}\ {\isasymexists}\isabound{s{\isacharprime}{\kern0pt}}{\isachardot}{\kern0pt}\ \isavar{s}\ {\isacharequal}{\kern0pt}\ \isaconst{Suc}\ \isabound{s{\isacharprime}{\kern0pt}}\ {\isasymand}\ {\isacharparenleft}{\kern0pt}\isaconst{sri{\isacharunderscore}{\kern0pt}host{\isachardot}{\kern0pt}rko}\ \isavar{E}\ \isavar{ar}\ \isavar{lv}\ \isavar{ante}\ \isavar{X}\ \isavar{bnd}\ \isavar{L}\ \isavar{Kp}\ \isabound{s{\isacharprime}{\kern0pt}}\ \isavar{a}\ {\isasymlbrace}\isaconst{True}{\isasymrbrace}\ {\isasymand}\ \isavar{r}\ {\isacharequal}{\kern0pt}\ {\isasymlbrace}\isaconst{True}{\isasymrbrace}\ {\isasymor}\ \isaconst{sri{\isacharunderscore}{\kern0pt}host{\isachardot}{\kern0pt}rko}\ \isavar{E}\ \isavar{ar}\ \isavar{lv}\ \isavar{ante}\ \isavar{X}\ \isavar{bnd}\ \isavar{L}\ \isavar{Kp}\ \isabound{s{\isacharprime}{\kern0pt}}\ \isavar{b}\ {\isasymlbrace}\isaconst{True}{\isasymrbrace}\ {\isasymand}\ \isavar{r}\ {\isacharequal}{\kern0pt}\ {\isasymlbrace}\isaconst{True}{\isasymrbrace}\ {\isasymor}\ \isaconst{sri{\isacharunderscore}{\kern0pt}host{\isachardot}{\kern0pt}rko}\ \isavar{E}\ \isavar{ar}\ \isavar{lv}\ \isavar{ante}\ \isavar{X}\ \isavar{bnd}\ \isavar{L}\ \isavar{Kp}\ \isabound{s{\isacharprime}{\kern0pt}}\ \isavar{a}\ {\isasymlbrace}\isaconst{False}{\isasymrbrace}\ {\isasymand}\ \isaconst{sri{\isacharunderscore}{\kern0pt}host{\isachardot}{\kern0pt}rko}\ \isavar{E}\ \isavar{ar}\ \isavar{lv}\ \isavar{ante}\ \isavar{X}\ \isavar{bnd}\ \isavar{L}\ \isavar{Kp}\ \isabound{s{\isacharprime}{\kern0pt}}\ \isavar{b}\ {\isasymlbrace}\isaconst{False}{\isasymrbrace}\ {\isasymand}\ \isavar{r}\ {\isacharequal}{\kern0pt}\ {\isasymlbrace}\isaconst{False}{\isasymrbrace}{\isacharparenright}{\kern0pt}}%
}%
\SNIP{Hybrids-Paper-Statements:thm:rko-riT+1-0}{%
\isakeywordONE{thm}\isamarkupfalse%
\ rko{\isacharunderscore}{\kern0pt}riT%
\isanewline%
}%
\SNIP{Hybrids-Paper-Statements:thm:rko-riT+1-1}{%
\isa{{\isasymlbrakk}\isaconst{sri{\isacharunderscore}{\kern0pt}host}\ \isavar{slt}\ \isavar{sR}\ \isavar{E}\ \isavar{ar}\ \isavar{lv}\ \isavar{ante}\ \isavar{X}{\isacharsemicolon}{\kern0pt}\ \isaconst{sri{\isacharunderscore}{\kern0pt}host{\isachardot}{\kern0pt}rkh}\ \isavar{E}\ \isavar{ar}\ \isavar{lv}\ \isavar{ante}\ \isavar{X}\ \isavar{bnd}\ \isavar{L}\ \isavar{Kp}\ \isavar{s}\ \isavar{t}\ {\isacharparenleft}{\kern0pt}\isaconst{rkhI}\ \isavar{k}\ \isavar{ts}{\isacharparenright}{\kern0pt}{\isacharsemicolon}{\kern0pt}\ \isaconst{length}\ \isavar{ts}\ {\isacharequal}{\kern0pt}\ \isavar{ar}\ \isavar{k}{\isacharsemicolon}{\kern0pt}\ \isaconst{length}\ \isavar{ns}\ {\isacharequal}{\kern0pt}\ \isavar{ar}\ \isavar{k}{\isacharsemicolon}{\kern0pt}\ {\isasymforall}\isabound{i}{\isacharless}{\kern0pt}\isavar{ar}\ \isavar{k}{\isachardot}{\kern0pt}\ \isaconst{sri{\isacharunderscore}{\kern0pt}host{\isachardot}{\kern0pt}rko}\ \isavar{E}\ \isavar{ar}\ \isavar{lv}\ \isavar{ante}\ \isavar{X}\ \isavar{bnd}\ \isavar{L}\ \isavar{Kp}\ \isavar{s}\ {\isacharparenleft}{\kern0pt}\isavar{ts}\ {\isacharbang}{\kern0pt}\ \isabound{i}{\isacharparenright}{\kern0pt}\ {\isacharparenleft}{\kern0pt}\isavar{ns}\ {\isacharbang}{\kern0pt}\ \isabound{i}{\isacharparenright}{\kern0pt}{\isacharsemicolon}{\kern0pt}\ {\isasymlbrace}\isavar{P}{\isasymrbrace}\ {\isasymle}\ \isavar{s}{\isacharsemicolon}{\kern0pt}\ \isaconst{prf{\isacharunderscore}{\kern0pt}derives{\isachardot}{\kern0pt}proves}\ {\isacharparenleft}{\kern0pt}\isaconst{sri{\isacharunderscore}{\kern0pt}host{\isachardot}{\kern0pt}sri{\isacharunderscore}{\kern0pt}derives}\ \isavar{E}\ \isavar{ar}\ \isavar{ante}\ \isavar{X}\ \isavar{bnd}{\isacharparenright}{\kern0pt}\ \isavar{P}\ {\isacharbraceleft}{\kern0pt}{\isacharbar}{\kern0pt}\isavar{ante}\ \isavar{k}\ {\isacharparenleft}{\kern0pt}\isaconst{map}\ \isaconst{trm{\isacharunderscore}{\kern0pt}num}\ \isavar{ns}{\isacharparenright}{\kern0pt}{\isacharbar}{\kern0pt}{\isacharbraceright}{\kern0pt}\ \isavar{b}{\isacharsemicolon}{\kern0pt}\ \isavar{L}\ {\isacharparenleft}{\kern0pt}\isavar{lv}\ \isavar{k}{\isacharparenright}{\kern0pt}\ {\isacharparenleft}{\kern0pt}\isavar{ante}\ \isavar{k}\ {\isacharparenleft}{\kern0pt}\isaconst{map}\ \isaconst{trm{\isacharunderscore}{\kern0pt}num}\ \isavar{ns}{\isacharparenright}{\kern0pt}{\isacharparenright}{\kern0pt}\ {\isasymlongrightarrow}\ {\isacharparenleft}{\kern0pt}{\isasymexists}\isabound{s{\isacharprime}{\kern0pt}}{\isachardot}{\kern0pt}\ \isaconst{sri{\isacharunderscore}{\kern0pt}host{\isachardot}{\kern0pt}rko}\ \isavar{E}\ \isavar{ar}\ \isavar{lv}\ \isavar{ante}\ \isavar{X}\ \isavar{bnd}\ \isavar{L}\ \isavar{Kp}\ \isabound{s{\isacharprime}{\kern0pt}}\ \isavar{b}\ {\isasymlbrace}\isaconst{True}{\isasymrbrace}{\isacharparenright}{\kern0pt}{\isasymrbrakk}\ {\isasymLongrightarrow}\ \isaconst{sri{\isacharunderscore}{\kern0pt}host{\isachardot}{\kern0pt}rko}\ \isavar{E}\ \isavar{ar}\ \isavar{lv}\ \isavar{ante}\ \isavar{X}\ \isavar{bnd}\ \isavar{L}\ \isavar{Kp}\ {\isacharparenleft}{\kern0pt}\isaconst{Suc}\ \isavar{s}{\isacharparenright}{\kern0pt}\ {\isacharparenleft}{\kern0pt}\isavar{t}\ \isactrlbold {\isasymcdot}\ \isavar{b}{\isacharparenright}{\kern0pt}\ {\isasymlbrace}\isaconst{True}{\isasymrbrace}}%
}%
\SNIP{Hybrids-Paper-Statements:thm:rko-subf-stable+1-0}{%
\isakeywordONE{thm}\isamarkupfalse%
\ rko{\isacharunderscore}{\kern0pt}subf{\isacharunderscore}{\kern0pt}stable%
\isanewline%
}%
\SNIP{Hybrids-Paper-Statements:thm:rko-subf-stable+1-1}{%
\isa{{\isasymlbrakk}\isaconst{sri{\isacharunderscore}{\kern0pt}host}\ \isavar{slt}\ \isavar{sR}\ \isavar{E}\ \isavar{ar}\ \isavar{lv}\ \isavar{ante}\ \isavar{X}{\isacharsemicolon}{\kern0pt}\ \isaconst{sri{\isacharunderscore}{\kern0pt}host{\isachardot}{\kern0pt}rko}\ \isavar{E}\ \isavar{ar}\ \isavar{lv}\ \isavar{ante}\ \isavar{X}\ \isavar{bnd}\ \isavar{L}\ \isavar{Kp}\ \isavar{s}\ \isavar{t}\ \isavar{r}{\isacharsemicolon}{\kern0pt}\ \isaconst{sri{\isacharunderscore}{\kern0pt}host{\isachardot}{\kern0pt}sri{\isacharunderscore}{\kern0pt}ws}\ \isavar{E}\ \isavar{{\isasymsigma}}{\isasymrbrakk}\ {\isasymLongrightarrow}\ {\isasymexists}\isabound{s{\isadigit{2}}}{\isachardot}{\kern0pt}\ \isaconst{sri{\isacharunderscore}{\kern0pt}host{\isachardot}{\kern0pt}rko}\ \isavar{E}\ \isavar{ar}\ \isavar{lv}\ \isavar{ante}\ \isavar{X}\ \isavar{bnd}\ \isavar{L}\ \isavar{Kp}\ \isabound{s{\isadigit{2}}}\ {\isacharparenleft}{\kern0pt}\isavar{{\isasymsigma}}\ {\isasymdownharpoonleft}\ \isavar{t}{\isacharparenright}{\kern0pt}\ \isavar{r}}%
}%
\SNIP{Hybrids-Paper-Statements:thm:rko-suc-inv+1-0}{%
\isakeywordONE{thm}\isamarkupfalse%
\ rko{\isacharunderscore}{\kern0pt}suc{\isacharunderscore}{\kern0pt}inv%
\isanewline%
}%
\SNIP{Hybrids-Paper-Statements:thm:rko-suc-inv+1-1}{%
\isa{{\isasymlbrakk}\isaconst{sri{\isacharunderscore}{\kern0pt}host}\ \isavar{slt}\ \isavar{sR}\ \isavar{E}\ \isavar{ar}\ \isavar{lv}\ \isavar{ante}\ \isavar{X}{\isacharsemicolon}{\kern0pt}\ \isaconst{sri{\isacharunderscore}{\kern0pt}host{\isachardot}{\kern0pt}rko}\ \isavar{E}\ \isavar{ar}\ \isavar{lv}\ \isavar{ante}\ \isavar{X}\ \isavar{bnd}\ \isavar{L}\ \isavar{Kp}\ \isavar{s}\ {\isacharparenleft}{\kern0pt}\isactrlbold S\ \isavar{a}{\isacharparenright}{\kern0pt}\ \isavar{r}{\isasymrbrakk}\ {\isasymLongrightarrow}\ {\isasymexists}\isabound{s{\isacharprime}{\kern0pt}}\ \isabound{ra}{\isachardot}{\kern0pt}\ \isavar{s}\ {\isacharequal}{\kern0pt}\ \isaconst{Suc}\ \isabound{s{\isacharprime}{\kern0pt}}\ {\isasymand}\ \isavar{r}\ {\isacharequal}{\kern0pt}\ \isaconst{Suc}\ \isabound{ra}\ {\isasymand}\ \isaconst{sri{\isacharunderscore}{\kern0pt}host{\isachardot}{\kern0pt}rko}\ \isavar{E}\ \isavar{ar}\ \isavar{lv}\ \isavar{ante}\ \isavar{X}\ \isavar{bnd}\ \isavar{L}\ \isavar{Kp}\ \isabound{s{\isacharprime}{\kern0pt}}\ \isavar{a}\ \isabound{ra}}%
}%
\SNIP{Hybrids-Paper-Statements:thm:rko-unique-excl+1-0}{%
\isakeywordONE{thm}\isamarkupfalse%
\ rko{\isacharunderscore}{\kern0pt}unique{\isacharunderscore}{\kern0pt}excl%
\isanewline%
}%
\SNIP{Hybrids-Paper-Statements:thm:rko-unique-excl+1-1}{%
\isa{{\isasymlbrakk}\isaconst{sri{\isacharunderscore}{\kern0pt}host}\ \isavar{slt}\ \isavar{sR}\ \isavar{E}\ \isavar{ar}\ \isavar{lv}\ \isavar{ante}\ \isavar{X}{\isacharsemicolon}{\kern0pt}\ \isaconst{sri{\isacharunderscore}{\kern0pt}host{\isachardot}{\kern0pt}rko}\ \isavar{E}\ \isavar{ar}\ \isavar{lv}\ \isavar{ante}\ \isavar{X}\ \isavar{bnd}\ \isavar{L}\ \isavar{Kp}\ \isavar{s}\ \isavar{t}\ \isavar{r}{\isasymrbrakk}\ {\isasymLongrightarrow}\ {\isacharparenleft}{\kern0pt}{\isasymforall}\isabound{s{\isacharprime}{\kern0pt}}\ \isabound{r{\isacharprime}{\kern0pt}}{\isachardot}{\kern0pt}\ \isaconst{sri{\isacharunderscore}{\kern0pt}host{\isachardot}{\kern0pt}rko}\ \isavar{E}\ \isavar{ar}\ \isavar{lv}\ \isavar{ante}\ \isavar{X}\ \isavar{bnd}\ \isavar{L}\ \isavar{Kp}\ \isabound{s{\isacharprime}{\kern0pt}}\ \isavar{t}\ \isabound{r{\isacharprime}{\kern0pt}}\ {\isasymlongrightarrow}\ \isabound{r{\isacharprime}{\kern0pt}}\ {\isacharequal}{\kern0pt}\ \isavar{r}{\isacharparenright}{\kern0pt}\ {\isasymand}\ {\isacharparenleft}{\kern0pt}{\isasymforall}\isabound{s{\isacharprime}{\kern0pt}}\ \isabound{w}{\isachardot}{\kern0pt}\ {\isasymnot}\ \isaconst{sri{\isacharunderscore}{\kern0pt}host{\isachardot}{\kern0pt}rkh}\ \isavar{E}\ \isavar{ar}\ \isavar{lv}\ \isavar{ante}\ \isavar{X}\ \isavar{bnd}\ \isavar{L}\ \isavar{Kp}\ \isabound{s{\isacharprime}{\kern0pt}}\ \isavar{t}\ \isabound{w}{\isacharparenright}{\kern0pt}}%
}%
\SNIP{Hybrids-Paper-Statements:thm:rkx-0+1-0}{%
\isakeywordONE{thm}\isamarkupfalse%
\ rkx{\isacharunderscore}{\kern0pt}{\isadigit{0}}%
\isanewline%
}%
\SNIP{Hybrids-Paper-Statements:thm:rkx-0+1-1}{%
\isa{\isaconst{sri{\isacharunderscore}{\kern0pt}host}\ \isavar{slt}\ \isavar{sR}\ \isavar{E}\ \isavar{ar}\ \isavar{lv}\ \isavar{ante}\ \isavar{X}\ {\isasymLongrightarrow}\ \isaconst{sri{\isacharunderscore}{\kern0pt}host{\isachardot}{\kern0pt}sri{\isacharunderscore}{\kern0pt}dx}\ \isavar{E}\ \isavar{P}\ \isavar{{\isasymGamma}}\ {\isacharparenleft}{\kern0pt}\isactrlbold {\isadigit{0}}\ \isactrlbold N{\isacharparenright}{\kern0pt}}%
}%
\SNIP{Hybrids-Paper-Statements:thm:rkx-R-suc+1-0}{%
\isakeywordONE{thm}\isamarkupfalse%
\ rkx{\isacharunderscore}{\kern0pt}R{\isacharunderscore}{\kern0pt}suc%
\isanewline%
}%
\SNIP{Hybrids-Paper-Statements:thm:rkx-R-suc+1-1}{%
\isa{{\isasymlbrakk}\isaconst{sri{\isacharunderscore}{\kern0pt}host}\ \isavar{slt}\ \isavar{sR}\ \isavar{E}\ \isavar{ar}\ \isavar{lv}\ \isavar{ante}\ \isavar{X}{\isacharsemicolon}{\kern0pt}\ \isavar{P}\ {\isasymC}{\isasymlbrakk}\isavar{{\isasymGamma}}\ {\isasymturnstile}\ \isavar{m}\ \isactrlbold N{\isasymrbrakk}{\isacharsemicolon}{\kern0pt}\ \isavar{P}\ {\isasymC}{\isasymlbrakk}\isavar{{\isasymGamma}}\ {\isasymturnstile}\ \isavar{h}\ \isactrlbold {\isasymcdot}\ \isavar{m}\ \isactrlbold {\isasymcdot}\ {\isacharparenleft}{\kern0pt}\isactrlbold R\ \isactrlbold {\isasymcdot}\ \isavar{g}\ \isactrlbold {\isasymcdot}\ \isavar{h}\ \isactrlbold {\isasymcdot}\ \isavar{m}{\isacharparenright}{\kern0pt}\ \isactrlbold N{\isasymrbrakk}{\isacharsemicolon}{\kern0pt}\ \isaconst{wftx}\ \isavar{E}\ \isavar{g}{\isasymrbrakk}\ {\isasymLongrightarrow}\ \isaconst{sri{\isacharunderscore}{\kern0pt}host{\isachardot}{\kern0pt}sri{\isacharunderscore}{\kern0pt}dx}\ \isavar{E}\ \isavar{P}\ \isavar{{\isasymGamma}}\ {\isacharparenleft}{\kern0pt}\isactrlbold R\ \isactrlbold {\isasymcdot}\ \isavar{g}\ \isactrlbold {\isasymcdot}\ \isavar{h}\ \isactrlbold {\isasymcdot}\ {\isacharparenleft}{\kern0pt}\isactrlbold S\ \isavar{m}{\isacharparenright}{\kern0pt}\ \isactrlbold {\isacharequal}{\kern0pt}\ \isavar{h}\ \isactrlbold {\isasymcdot}\ \isavar{m}\ \isactrlbold {\isasymcdot}\ {\isacharparenleft}{\kern0pt}\isactrlbold R\ \isactrlbold {\isasymcdot}\ \isavar{g}\ \isactrlbold {\isasymcdot}\ \isavar{h}\ \isactrlbold {\isasymcdot}\ \isavar{m}{\isacharparenright}{\kern0pt}{\isacharparenright}{\kern0pt}}%
}%
\SNIP{Hybrids-Paper-Statements:thm:rkx-allE+1-0}{%
\isakeywordONE{thm}\isamarkupfalse%
\ rkx{\isacharunderscore}{\kern0pt}allE%
\isanewline%
}%
\SNIP{Hybrids-Paper-Statements:thm:rkx-allE+1-1}{%
\isa{{\isasymlbrakk}\isaconst{sri{\isacharunderscore}{\kern0pt}host}\ \isavar{slt}\ \isavar{sR}\ \isavar{E}\ \isavar{ar}\ \isavar{lv}\ \isavar{ante}\ \isavar{X}{\isacharsemicolon}{\kern0pt}\ \isavar{P}\ {\isasymC}{\isasymlbrakk}\isavar{{\isasymGamma}}\ {\isasymturnstile}\ \isactrlbold A\ \isactrlbold {\isasymcdot}\ \isavar{f}{\isasymrbrakk}{\isacharsemicolon}{\kern0pt}\ \isavar{P}\ {\isasymC}{\isasymlbrakk}\isavar{{\isasymGamma}}\ {\isasymturnstile}\ \isavar{a}\ \isactrlbold N{\isasymrbrakk}{\isasymrbrakk}\ {\isasymLongrightarrow}\ \isaconst{sri{\isacharunderscore}{\kern0pt}host{\isachardot}{\kern0pt}sri{\isacharunderscore}{\kern0pt}dx}\ \isavar{E}\ \isavar{P}\ \isavar{{\isasymGamma}}\ {\isacharparenleft}{\kern0pt}\isavar{f}\ \isactrlbold {\isasymcdot}\ \isavar{a}{\isacharparenright}{\kern0pt}}%
}%
\SNIP{Hybrids-Paper-Statements:thm:rkx-allI+1-0}{%
\isakeywordONE{thm}\isamarkupfalse%
\ rkx{\isacharunderscore}{\kern0pt}allI%
\isanewline%
}%
\SNIP{Hybrids-Paper-Statements:thm:rkx-allI+1-1}{%
\isa{{\isasymlbrakk}\isaconst{sri{\isacharunderscore}{\kern0pt}host}\ \isavar{slt}\ \isavar{sR}\ \isavar{E}\ \isavar{ar}\ \isavar{lv}\ \isavar{ante}\ \isavar{X}{\isacharsemicolon}{\kern0pt}\ \isavar{P}\ {\isasymC}{\isasymlbrakk}\isactrlbold v\isactrlsub {\isadigit{0}}\ \isactrlbold N\ {\isasymtriangleright}\ {\isasymupharpoonleft}\isavar{{\isasymGamma}}\ {\isasymturnstile}\ {\isacharparenleft}{\kern0pt}{\isasymupharpoonleft}\isavar{f}{\isacharparenright}{\kern0pt}\ \isactrlbold {\isasymcdot}\ \isactrlbold v\isactrlsub {\isadigit{0}}{\isasymrbrakk}{\isasymrbrakk}\ {\isasymLongrightarrow}\ \isaconst{sri{\isacharunderscore}{\kern0pt}host{\isachardot}{\kern0pt}sri{\isacharunderscore}{\kern0pt}dx}\ \isavar{E}\ \isavar{P}\ \isavar{{\isasymGamma}}\ {\isacharparenleft}{\kern0pt}\isactrlbold A\ \isactrlbold {\isasymcdot}\ \isavar{f}{\isacharparenright}{\kern0pt}}%
}%
\SNIP{Hybrids-Paper-Statements:thm:rkx-bot-TE+1-0}{%
\isakeywordONE{thm}\isamarkupfalse%
\ rkx{\isacharunderscore}{\kern0pt}bot{\isacharunderscore}{\kern0pt}TE%
\isanewline%
}%
\SNIP{Hybrids-Paper-Statements:thm:rkx-bot-TE+1-1}{%
\isa{{\isasymlbrakk}\isaconst{sri{\isacharunderscore}{\kern0pt}host}\ \isavar{slt}\ \isavar{sR}\ \isavar{E}\ \isavar{ar}\ \isavar{lv}\ \isavar{ante}\ \isavar{X}{\isacharsemicolon}{\kern0pt}\ \isavar{P}\ {\isasymC}{\isasymlbrakk}\isavar{{\isasymGamma}}\ {\isasymturnstile}\ \isactrlbold {\isasymbottom}\ \isactrlbold N{\isasymrbrakk}{\isacharsemicolon}{\kern0pt}\ \isaconst{wftx}\ \isavar{E}\ \isavar{p}{\isasymrbrakk}\ {\isasymLongrightarrow}\ \isaconst{sri{\isacharunderscore}{\kern0pt}host{\isachardot}{\kern0pt}sri{\isacharunderscore}{\kern0pt}dx}\ \isavar{E}\ \isavar{P}\ \isavar{{\isasymGamma}}\ \isavar{p}}%
}%
\SNIP{Hybrids-Paper-Statements:thm:rkx-conv+1-0}{%
\isakeywordONE{thm}\isamarkupfalse%
\ rkx{\isacharunderscore}{\kern0pt}conv%
\isanewline%
}%
\SNIP{Hybrids-Paper-Statements:thm:rkx-conv+1-1}{%
\isa{{\isasymlbrakk}\isaconst{sri{\isacharunderscore}{\kern0pt}host}\ \isavar{slt}\ \isavar{sR}\ \isavar{E}\ \isavar{ar}\ \isavar{lv}\ \isavar{ante}\ \isavar{X}{\isacharsemicolon}{\kern0pt}\ \isavar{P}\ {\isasymC}{\isasymlbrakk}\isavar{{\isasymGamma}}\ {\isasymturnstile}\ \isavar{c{\isacharprime}{\kern0pt}}{\isasymrbrakk}{\isacharsemicolon}{\kern0pt}\ \isaconst{hstepx}\ \isavar{E}\ \isavar{c}\ \isavar{c{\isacharprime}{\kern0pt}}{\isasymrbrakk}\ {\isasymLongrightarrow}\ \isaconst{sri{\isacharunderscore}{\kern0pt}host{\isachardot}{\kern0pt}sri{\isacharunderscore}{\kern0pt}dx}\ \isavar{E}\ \isavar{P}\ \isavar{{\isasymGamma}}\ \isavar{c}}%
}%
\SNIP{Hybrids-Paper-Statements:thm:rkx-convE+1-0}{%
\isakeywordONE{thm}\isamarkupfalse%
\ rkx{\isacharunderscore}{\kern0pt}convE%
\isanewline%
}%
\SNIP{Hybrids-Paper-Statements:thm:rkx-convE+1-1}{%
\isa{{\isasymlbrakk}\isaconst{sri{\isacharunderscore}{\kern0pt}host}\ \isavar{slt}\ \isavar{sR}\ \isavar{E}\ \isavar{ar}\ \isavar{lv}\ \isavar{ante}\ \isavar{X}{\isacharsemicolon}{\kern0pt}\ \isavar{P}\ {\isasymC}{\isasymlbrakk}\isavar{{\isasymGamma}}\ {\isasymturnstile}\ \isavar{c}{\isasymrbrakk}{\isacharsemicolon}{\kern0pt}\ \isaconst{hstepx}\ \isavar{E}\ \isavar{c}\ \isavar{c{\isacharprime}{\kern0pt}}{\isasymrbrakk}\ {\isasymLongrightarrow}\ \isaconst{sri{\isacharunderscore}{\kern0pt}host{\isachardot}{\kern0pt}sri{\isacharunderscore}{\kern0pt}dx}\ \isavar{E}\ \isavar{P}\ \isavar{{\isasymGamma}}\ \isavar{c{\isacharprime}{\kern0pt}}}%
}%
\SNIP{Hybrids-Paper-Statements:thm:rkx-conv-eq+1-0}{%
\isakeywordONE{thm}\isamarkupfalse%
\ rkx{\isacharunderscore}{\kern0pt}conv{\isacharunderscore}{\kern0pt}eq%
\isanewline%
}%
\SNIP{Hybrids-Paper-Statements:thm:rkx-conv-eq+1-1}{%
\isa{{\isasymlbrakk}\isaconst{sri{\isacharunderscore}{\kern0pt}host}\ \isavar{slt}\ \isavar{sR}\ \isavar{E}\ \isavar{ar}\ \isavar{lv}\ \isavar{ante}\ \isavar{X}{\isacharsemicolon}{\kern0pt}\ \isavar{P}\ {\isasymC}{\isasymlbrakk}\isavar{{\isasymGamma}}\ {\isasymturnstile}\ \isavar{c{\isacharprime}{\kern0pt}}\ \isactrlbold N{\isasymrbrakk}{\isacharsemicolon}{\kern0pt}\ \isaconst{hstepx}\ \isavar{E}\ \isavar{c}\ \isavar{c{\isacharprime}{\kern0pt}}{\isasymrbrakk}\ {\isasymLongrightarrow}\ \isaconst{sri{\isacharunderscore}{\kern0pt}host{\isachardot}{\kern0pt}sri{\isacharunderscore}{\kern0pt}dx}\ \isavar{E}\ \isavar{P}\ \isavar{{\isasymGamma}}\ {\isacharparenleft}{\kern0pt}\isavar{c}\ \isactrlbold {\isacharequal}{\kern0pt}\ \isavar{c{\isacharprime}{\kern0pt}}{\isacharparenright}{\kern0pt}}%
}%
\SNIP{Hybrids-Paper-Statements:thm:rkx-conv-negE+1-0}{%
\isakeywordONE{thm}\isamarkupfalse%
\ rkx{\isacharunderscore}{\kern0pt}conv{\isacharunderscore}{\kern0pt}negE%
\isanewline%
}%
\SNIP{Hybrids-Paper-Statements:thm:rkx-conv-negE+1-1}{%
\isa{{\isasymlbrakk}\isaconst{sri{\isacharunderscore}{\kern0pt}host}\ \isavar{slt}\ \isavar{sR}\ \isavar{E}\ \isavar{ar}\ \isavar{lv}\ \isavar{ante}\ \isavar{X}{\isacharsemicolon}{\kern0pt}\ \isavar{P}\ {\isasymC}{\isasymlbrakk}\isavar{{\isasymGamma}}\ {\isasymturnstile}\ \isactrlbold {\isasymnot}\isavar{c}{\isasymrbrakk}{\isacharsemicolon}{\kern0pt}\ \isaconst{hstepx}\ \isavar{E}\ \isavar{c}\ \isavar{c{\isacharprime}{\kern0pt}}{\isasymrbrakk}\ {\isasymLongrightarrow}\ \isaconst{sri{\isacharunderscore}{\kern0pt}host{\isachardot}{\kern0pt}sri{\isacharunderscore}{\kern0pt}dx}\ \isavar{E}\ \isavar{P}\ \isavar{{\isasymGamma}}\ {\isacharparenleft}{\kern0pt}\isactrlbold {\isasymnot}\isavar{c{\isacharprime}{\kern0pt}}{\isacharparenright}{\kern0pt}}%
}%
\SNIP{Hybrids-Paper-Statements:thm:rkx-cut+1-0}{%
\isakeywordONE{thm}\isamarkupfalse%
\ rkx{\isacharunderscore}{\kern0pt}cut%
\isanewline%
}%
\SNIP{Hybrids-Paper-Statements:thm:rkx-cut+1-1}{%
\isa{{\isasymlbrakk}\isaconst{sri{\isacharunderscore}{\kern0pt}host}\ \isavar{slt}\ \isavar{sR}\ \isavar{E}\ \isavar{ar}\ \isavar{lv}\ \isavar{ante}\ \isavar{X}{\isacharsemicolon}{\kern0pt}\ \isavar{P}\ {\isasymC}{\isasymlbrakk}\isavar{{\isasymGamma}}\ {\isasymturnstile}\ \isavar{a}{\isasymrbrakk}{\isacharsemicolon}{\kern0pt}\ \isavar{P}\ {\isasymC}{\isasymlbrakk}\isavar{a}\ {\isasymtriangleright}\ \isavar{{\isasymGamma}}\ {\isasymturnstile}\ \isavar{c}{\isasymrbrakk}{\isasymrbrakk}\ {\isasymLongrightarrow}\ \isaconst{sri{\isacharunderscore}{\kern0pt}host{\isachardot}{\kern0pt}sri{\isacharunderscore}{\kern0pt}dx}\ \isavar{E}\ \isavar{P}\ \isavar{{\isasymGamma}}\ \isavar{c}}%
}%
\SNIP{Hybrids-Paper-Statements:thm:rkx-disjE3+1-0}{%
\isakeywordONE{thm}\isamarkupfalse%
\ rkx{\isacharunderscore}{\kern0pt}disjE{\isadigit{3}}%
\isanewline%
}%
\SNIP{Hybrids-Paper-Statements:thm:rkx-disjE3+1-1}{%
\isa{{\isasymlbrakk}\isaconst{sri{\isacharunderscore}{\kern0pt}host}\ \isavar{slt}\ \isavar{sR}\ \isavar{E}\ \isavar{ar}\ \isavar{lv}\ \isavar{ante}\ \isavar{X}{\isacharsemicolon}{\kern0pt}\ \isavar{P}\ {\isasymC}{\isasymlbrakk}\isavar{{\isasymGamma}}\ {\isasymturnstile}\ \isactrlbold {\isasymnot}{\isacharparenleft}{\kern0pt}\isavar{a}\ \isactrlbold {\isasymor}\ \isavar{b}{\isacharparenright}{\kern0pt}{\isasymrbrakk}{\isasymrbrakk}\ {\isasymLongrightarrow}\ \isaconst{sri{\isacharunderscore}{\kern0pt}host{\isachardot}{\kern0pt}sri{\isacharunderscore}{\kern0pt}dx}\ \isavar{E}\ \isavar{P}\ \isavar{{\isasymGamma}}\ {\isacharparenleft}{\kern0pt}\isactrlbold {\isasymnot}\isavar{b}{\isacharparenright}{\kern0pt}}%
}%
\SNIP{Hybrids-Paper-Statements:thm:rkx-disjI1+1-0}{%
\isakeywordONE{thm}\isamarkupfalse%
\ rkx{\isacharunderscore}{\kern0pt}disjI{\isadigit{1}}%
\isanewline%
}%
\SNIP{Hybrids-Paper-Statements:thm:rkx-disjI1+1-1}{%
\isa{{\isasymlbrakk}\isaconst{sri{\isacharunderscore}{\kern0pt}host}\ \isavar{slt}\ \isavar{sR}\ \isavar{E}\ \isavar{ar}\ \isavar{lv}\ \isavar{ante}\ \isavar{X}{\isacharsemicolon}{\kern0pt}\ \isavar{P}\ {\isasymC}{\isasymlbrakk}\isavar{{\isasymGamma}}\ {\isasymturnstile}\ \isavar{a}{\isasymrbrakk}{\isacharsemicolon}{\kern0pt}\ \isaconst{wftx}\ \isavar{E}\ \isavar{b}{\isasymrbrakk}\ {\isasymLongrightarrow}\ \isaconst{sri{\isacharunderscore}{\kern0pt}host{\isachardot}{\kern0pt}sri{\isacharunderscore}{\kern0pt}dx}\ \isavar{E}\ \isavar{P}\ \isavar{{\isasymGamma}}\ {\isacharparenleft}{\kern0pt}\isavar{a}\ \isactrlbold {\isasymor}\ \isavar{b}{\isacharparenright}{\kern0pt}}%
}%
\SNIP{Hybrids-Paper-Statements:thm:rkx-dnegE+1-0}{%
\isakeywordONE{thm}\isamarkupfalse%
\ rkx{\isacharunderscore}{\kern0pt}dnegE%
\isanewline%
}%
\SNIP{Hybrids-Paper-Statements:thm:rkx-dnegE+1-1}{%
\isa{{\isasymlbrakk}\isaconst{sri{\isacharunderscore}{\kern0pt}host}\ \isavar{slt}\ \isavar{sR}\ \isavar{E}\ \isavar{ar}\ \isavar{lv}\ \isavar{ante}\ \isavar{X}{\isacharsemicolon}{\kern0pt}\ \isavar{P}\ {\isasymC}{\isasymlbrakk}\isavar{{\isasymGamma}}\ {\isasymturnstile}\ \isactrlbold {\isasymnot}\isactrlbold {\isasymnot}\isavar{a}{\isasymrbrakk}{\isasymrbrakk}\ {\isasymLongrightarrow}\ \isaconst{sri{\isacharunderscore}{\kern0pt}host{\isachardot}{\kern0pt}sri{\isacharunderscore}{\kern0pt}dx}\ \isavar{E}\ \isavar{P}\ \isavar{{\isasymGamma}}\ \isavar{a}}%
}%
\SNIP{Hybrids-Paper-Statements:thm:rkx-dnegI+1-0}{%
\isakeywordONE{thm}\isamarkupfalse%
\ rkx{\isacharunderscore}{\kern0pt}dnegI%
\isanewline%
}%
\SNIP{Hybrids-Paper-Statements:thm:rkx-dnegI+1-1}{%
\isa{{\isasymlbrakk}\isaconst{sri{\isacharunderscore}{\kern0pt}host}\ \isavar{slt}\ \isavar{sR}\ \isavar{E}\ \isavar{ar}\ \isavar{lv}\ \isavar{ante}\ \isavar{X}{\isacharsemicolon}{\kern0pt}\ \isavar{P}\ {\isasymC}{\isasymlbrakk}\isavar{{\isasymGamma}}\ {\isasymturnstile}\ \isavar{a}{\isasymrbrakk}{\isasymrbrakk}\ {\isasymLongrightarrow}\ \isaconst{sri{\isacharunderscore}{\kern0pt}host{\isachardot}{\kern0pt}sri{\isacharunderscore}{\kern0pt}dx}\ \isavar{E}\ \isavar{P}\ \isavar{{\isasymGamma}}\ {\isacharparenleft}{\kern0pt}\isactrlbold {\isasymnot}\isactrlbold {\isasymnot}\isavar{a}{\isacharparenright}{\kern0pt}}%
}%
\SNIP{Hybrids-Paper-Statements:thm:rkx-eqTE+1-0}{%
\isakeywordONE{thm}\isamarkupfalse%
\ rkx{\isacharunderscore}{\kern0pt}eqTE%
\isanewline%
}%
\SNIP{Hybrids-Paper-Statements:thm:rkx-eqTE+1-1}{%
\isa{{\isasymlbrakk}\isaconst{sri{\isacharunderscore}{\kern0pt}host}\ \isavar{slt}\ \isavar{sR}\ \isavar{E}\ \isavar{ar}\ \isavar{lv}\ \isavar{ante}\ \isavar{X}{\isacharsemicolon}{\kern0pt}\ \isavar{P}\ {\isasymC}{\isasymlbrakk}\isavar{{\isasymGamma}}\ {\isasymturnstile}\ \isavar{a}\ \isactrlbold {\isacharequal}{\kern0pt}\ \isavar{b}\ \isactrlbold B{\isasymrbrakk}{\isasymrbrakk}\ {\isasymLongrightarrow}\ \isaconst{sri{\isacharunderscore}{\kern0pt}host{\isachardot}{\kern0pt}sri{\isacharunderscore}{\kern0pt}dx}\ \isavar{E}\ \isavar{P}\ \isavar{{\isasymGamma}}\ {\isacharparenleft}{\kern0pt}{\isacharparenleft}{\kern0pt}\isavar{a}\ \isactrlbold N{\isacharparenright}{\kern0pt}\ \isactrlbold {\isasymand}\ {\isacharparenleft}{\kern0pt}\isavar{b}\ \isactrlbold N{\isacharparenright}{\kern0pt}{\isacharparenright}{\kern0pt}}%
}%
\SNIP{Hybrids-Paper-Statements:thm:rkx-eqTI+1-0}{%
\isakeywordONE{thm}\isamarkupfalse%
\ rkx{\isacharunderscore}{\kern0pt}eqTI%
\isanewline%
}%
\SNIP{Hybrids-Paper-Statements:thm:rkx-eqTI+1-1}{%
\isa{{\isasymlbrakk}\isaconst{sri{\isacharunderscore}{\kern0pt}host}\ \isavar{slt}\ \isavar{sR}\ \isavar{E}\ \isavar{ar}\ \isavar{lv}\ \isavar{ante}\ \isavar{X}{\isacharsemicolon}{\kern0pt}\ \isavar{P}\ {\isasymC}{\isasymlbrakk}\isavar{{\isasymGamma}}\ {\isasymturnstile}\ \isavar{a}\ \isactrlbold N{\isasymrbrakk}{\isacharsemicolon}{\kern0pt}\ \isavar{P}\ {\isasymC}{\isasymlbrakk}\isavar{{\isasymGamma}}\ {\isasymturnstile}\ \isavar{b}\ \isactrlbold N{\isasymrbrakk}{\isasymrbrakk}\ {\isasymLongrightarrow}\ \isaconst{sri{\isacharunderscore}{\kern0pt}host{\isachardot}{\kern0pt}sri{\isacharunderscore}{\kern0pt}dx}\ \isavar{E}\ \isavar{P}\ \isavar{{\isasymGamma}}\ {\isacharparenleft}{\kern0pt}\isavar{a}\ \isactrlbold {\isacharequal}{\kern0pt}\ \isavar{b}\ \isactrlbold B{\isacharparenright}{\kern0pt}}%
}%
\SNIP{Hybrids-Paper-Statements:thm:rkx-eq-refl1+1-0}{%
\isakeywordONE{thm}\isamarkupfalse%
\ rkx{\isacharunderscore}{\kern0pt}eq{\isacharunderscore}{\kern0pt}refl{\isadigit{1}}%
\isanewline%
}%
\SNIP{Hybrids-Paper-Statements:thm:rkx-eq-refl1+1-1}{%
\isa{{\isasymlbrakk}\isaconst{sri{\isacharunderscore}{\kern0pt}host}\ \isavar{slt}\ \isavar{sR}\ \isavar{E}\ \isavar{ar}\ \isavar{lv}\ \isavar{ante}\ \isavar{X}{\isacharsemicolon}{\kern0pt}\ \isavar{P}\ {\isasymC}{\isasymlbrakk}\isavar{{\isasymGamma}}\ {\isasymturnstile}\ \isavar{a}\ \isactrlbold N{\isasymrbrakk}{\isasymrbrakk}\ {\isasymLongrightarrow}\ \isaconst{sri{\isacharunderscore}{\kern0pt}host{\isachardot}{\kern0pt}sri{\isacharunderscore}{\kern0pt}dx}\ \isavar{E}\ \isavar{P}\ \isavar{{\isasymGamma}}\ {\isacharparenleft}{\kern0pt}\isavar{a}\ \isactrlbold {\isacharequal}{\kern0pt}\ \isavar{a}{\isacharparenright}{\kern0pt}}%
}%
\SNIP{Hybrids-Paper-Statements:thm:rkx-eq-refl2+1-0}{%
\isakeywordONE{thm}\isamarkupfalse%
\ rkx{\isacharunderscore}{\kern0pt}eq{\isacharunderscore}{\kern0pt}refl{\isadigit{2}}%
\isanewline%
}%
\SNIP{Hybrids-Paper-Statements:thm:rkx-eq-refl2+1-1}{%
\isa{{\isasymlbrakk}\isaconst{sri{\isacharunderscore}{\kern0pt}host}\ \isavar{slt}\ \isavar{sR}\ \isavar{E}\ \isavar{ar}\ \isavar{lv}\ \isavar{ante}\ \isavar{X}{\isacharsemicolon}{\kern0pt}\ \isavar{P}\ {\isasymC}{\isasymlbrakk}\isavar{{\isasymGamma}}\ {\isasymturnstile}\ \isavar{a}\ \isactrlbold {\isacharequal}{\kern0pt}\ \isavar{a}{\isasymrbrakk}{\isasymrbrakk}\ {\isasymLongrightarrow}\ \isaconst{sri{\isacharunderscore}{\kern0pt}host{\isachardot}{\kern0pt}sri{\isacharunderscore}{\kern0pt}dx}\ \isavar{E}\ \isavar{P}\ \isavar{{\isasymGamma}}\ {\isacharparenleft}{\kern0pt}\isavar{a}\ \isactrlbold N{\isacharparenright}{\kern0pt}}%
}%
\SNIP{Hybrids-Paper-Statements:thm:rkx-eq-subs+1-0}{%
\isakeywordONE{thm}\isamarkupfalse%
\ rkx{\isacharunderscore}{\kern0pt}eq{\isacharunderscore}{\kern0pt}subs%
\isanewline%
}%
\SNIP{Hybrids-Paper-Statements:thm:rkx-eq-subs+1-1}{%
\isa{{\isasymlbrakk}\isaconst{sri{\isacharunderscore}{\kern0pt}host}\ \isavar{slt}\ \isavar{sR}\ \isavar{E}\ \isavar{ar}\ \isavar{lv}\ \isavar{ante}\ \isavar{X}{\isacharsemicolon}{\kern0pt}\ \isavar{P}\ {\isasymC}{\isasymlbrakk}\isavar{{\isasymGamma}}\ {\isasymturnstile}\ \isavar{a}\ \isactrlbold {\isacharequal}{\kern0pt}\ \isavar{b}{\isasymrbrakk}{\isacharsemicolon}{\kern0pt}\ \isavar{P}\ {\isasymC}{\isasymlbrakk}\isavar{{\isasymGamma}}\ {\isasymturnstile}\ {\isacharbrackleft}{\kern0pt}\isavar{i}{\isasymZpinj}\isavar{a}{\isacharbrackright}{\kern0pt}\isavar{p}{\isasymrbrakk}{\isacharsemicolon}{\kern0pt}\ \isaconst{wftx}\ \isavar{E}\ \isavar{p}{\isasymrbrakk}\ {\isasymLongrightarrow}\ \isaconst{sri{\isacharunderscore}{\kern0pt}host{\isachardot}{\kern0pt}sri{\isacharunderscore}{\kern0pt}dx}\ \isavar{E}\ \isavar{P}\ \isavar{{\isasymGamma}}\ {\isacharparenleft}{\kern0pt}{\isacharbrackleft}{\kern0pt}\isavar{i}{\isasymZpinj}\isavar{b}{\isacharbrackright}{\kern0pt}\isavar{p}{\isacharparenright}{\kern0pt}}%
}%
\SNIP{Hybrids-Paper-Statements:thm:rkx-eq-sym+1-0}{%
\isakeywordONE{thm}\isamarkupfalse%
\ rkx{\isacharunderscore}{\kern0pt}eq{\isacharunderscore}{\kern0pt}sym%
\isanewline%
}%
\SNIP{Hybrids-Paper-Statements:thm:rkx-eq-sym+1-1}{%
\isa{{\isasymlbrakk}\isaconst{sri{\isacharunderscore}{\kern0pt}host}\ \isavar{slt}\ \isavar{sR}\ \isavar{E}\ \isavar{ar}\ \isavar{lv}\ \isavar{ante}\ \isavar{X}{\isacharsemicolon}{\kern0pt}\ \isavar{P}\ {\isasymC}{\isasymlbrakk}\isavar{{\isasymGamma}}\ {\isasymturnstile}\ \isavar{a}\ \isactrlbold {\isacharequal}{\kern0pt}\ \isavar{b}{\isasymrbrakk}{\isasymrbrakk}\ {\isasymLongrightarrow}\ \isaconst{sri{\isacharunderscore}{\kern0pt}host{\isachardot}{\kern0pt}sri{\isacharunderscore}{\kern0pt}dx}\ \isavar{E}\ \isavar{P}\ \isavar{{\isasymGamma}}\ {\isacharparenleft}{\kern0pt}\isavar{b}\ \isactrlbold {\isacharequal}{\kern0pt}\ \isavar{a}{\isacharparenright}{\kern0pt}}%
}%
\SNIP{Hybrids-Paper-Statements:thm:rkx-false-eqE+1-0}{%
\isakeywordONE{thm}\isamarkupfalse%
\ rkx{\isacharunderscore}{\kern0pt}false{\isacharunderscore}{\kern0pt}eqE%
\isanewline%
}%
\SNIP{Hybrids-Paper-Statements:thm:rkx-false-eqE+1-1}{%
\isa{{\isasymlbrakk}\isaconst{sri{\isacharunderscore}{\kern0pt}host}\ \isavar{slt}\ \isavar{sR}\ \isavar{E}\ \isavar{ar}\ \isavar{lv}\ \isavar{ante}\ \isavar{X}{\isacharsemicolon}{\kern0pt}\ \isavar{P}\ {\isasymC}{\isasymlbrakk}\isavar{{\isasymGamma}}\ {\isasymturnstile}\ \isavar{a}\ \isactrlbold {\isacharequal}{\kern0pt}\ \isactrlbold n{\isadigit{0}}{\isasymrbrakk}{\isasymrbrakk}\ {\isasymLongrightarrow}\ \isaconst{sri{\isacharunderscore}{\kern0pt}host{\isachardot}{\kern0pt}sri{\isacharunderscore}{\kern0pt}dx}\ \isavar{E}\ \isavar{P}\ \isavar{{\isasymGamma}}\ {\isacharparenleft}{\kern0pt}\isactrlbold {\isasymnot}\isavar{a}{\isacharparenright}{\kern0pt}}%
}%
\SNIP{Hybrids-Paper-Statements:thm:rkx-hyp+1-0}{%
\isakeywordONE{thm}\isamarkupfalse%
\ rkx{\isacharunderscore}{\kern0pt}hyp%
\isanewline%
}%
\SNIP{Hybrids-Paper-Statements:thm:rkx-hyp+1-1}{%
\isa{{\isasymlbrakk}\isaconst{sri{\isacharunderscore}{\kern0pt}host}\ \isavar{slt}\ \isavar{sR}\ \isavar{E}\ \isavar{ar}\ \isavar{lv}\ \isavar{ante}\ \isavar{X}{\isacharsemicolon}{\kern0pt}\ \isaconst{wftx}\ \isavar{E}\ \isavar{c}{\isasymrbrakk}\ {\isasymLongrightarrow}\ \isaconst{sri{\isacharunderscore}{\kern0pt}host{\isachardot}{\kern0pt}sri{\isacharunderscore}{\kern0pt}dx}\ \isavar{E}\ \isavar{P}\ {\isacharparenleft}{\kern0pt}\isavar{c}\ {\isasymtriangleright}\ \isavar{{\isasymGamma}}{\isacharparenright}{\kern0pt}\ \isavar{c}}%
}%
\SNIP{Hybrids-Paper-Statements:thm:rkx-nat-ind+1-0}{%
\isakeywordONE{thm}\isamarkupfalse%
\ rkx{\isacharunderscore}{\kern0pt}nat{\isacharunderscore}{\kern0pt}ind%
\isanewline%
}%
\SNIP{Hybrids-Paper-Statements:thm:rkx-nat-ind+1-1}{%
\isa{{\isasymlbrakk}\isaconst{sri{\isacharunderscore}{\kern0pt}host}\ \isavar{slt}\ \isavar{sR}\ \isavar{E}\ \isavar{ar}\ \isavar{lv}\ \isavar{ante}\ \isavar{X}{\isacharsemicolon}{\kern0pt}\ \isavar{P}\ {\isasymC}{\isasymlbrakk}\isavar{{\isasymGamma}}\ {\isasymturnstile}\ {\isacharbrackleft}{\kern0pt}\isavar{i}{\isasymZpinj}\isactrlbold {\isadigit{0}}{\isacharbrackright}{\kern0pt}\isavar{c}{\isasymrbrakk}{\isacharsemicolon}{\kern0pt}\ \isavar{P}\ {\isasymC}{\isasymlbrakk}\isaconst{trmVar}\ \isavar{i}\ \isactrlbold N\ {\isasymtriangleright}\ \isavar{c}\ {\isasymtriangleright}\ \isavar{{\isasymGamma}}\ {\isasymturnstile}\ {\isacharbrackleft}{\kern0pt}\isavar{i}{\isasymZpinj}\isactrlbold S\ \isaconst{trmVar}\ \isavar{i}{\isacharbrackright}{\kern0pt}\isavar{c}{\isasymrbrakk}{\isacharsemicolon}{\kern0pt}\ \isavar{P}\ {\isasymC}{\isasymlbrakk}\isavar{{\isasymGamma}}\ {\isasymturnstile}\ \isavar{a}\ \isactrlbold N{\isasymrbrakk}{\isacharsemicolon}{\kern0pt}\ \isaconst{wftx}\ \isavar{E}\ \isavar{c}{\isacharsemicolon}{\kern0pt}\ {\isasymnot}\ \isaconst{free}\ \isavar{i}\ \isavar{{\isasymGamma}}{\isasymrbrakk}\ {\isasymLongrightarrow}\ \isaconst{sri{\isacharunderscore}{\kern0pt}host{\isachardot}{\kern0pt}sri{\isacharunderscore}{\kern0pt}dx}\ \isavar{E}\ \isavar{P}\ \isavar{{\isasymGamma}}\ {\isacharparenleft}{\kern0pt}{\isacharbrackleft}{\kern0pt}\isavar{i}{\isasymZpinj}\isavar{a}{\isacharbrackright}{\kern0pt}\isavar{c}{\isacharparenright}{\kern0pt}}%
}%
\SNIP{Hybrids-Paper-Statements:thm:rkx-ne-sym+1-0}{%
\isakeywordONE{thm}\isamarkupfalse%
\ rkx{\isacharunderscore}{\kern0pt}ne{\isacharunderscore}{\kern0pt}sym%
\isanewline%
}%
\SNIP{Hybrids-Paper-Statements:thm:rkx-ne-sym+1-1}{%
\isa{{\isasymlbrakk}\isaconst{sri{\isacharunderscore}{\kern0pt}host}\ \isavar{slt}\ \isavar{sR}\ \isavar{E}\ \isavar{ar}\ \isavar{lv}\ \isavar{ante}\ \isavar{X}{\isacharsemicolon}{\kern0pt}\ \isavar{P}\ {\isasymC}{\isasymlbrakk}\isavar{{\isasymGamma}}\ {\isasymturnstile}\ \isavar{a}\ \isactrlbold {\isasymnoteq}\ \isavar{b}{\isasymrbrakk}{\isasymrbrakk}\ {\isasymLongrightarrow}\ \isaconst{sri{\isacharunderscore}{\kern0pt}host{\isachardot}{\kern0pt}sri{\isacharunderscore}{\kern0pt}dx}\ \isavar{E}\ \isavar{P}\ \isavar{{\isasymGamma}}\ {\isacharparenleft}{\kern0pt}\isavar{b}\ \isactrlbold {\isasymnoteq}\ \isavar{a}{\isacharparenright}{\kern0pt}}%
}%
\SNIP{Hybrids-Paper-Statements:thm:rkx-negE+1-0}{%
\isakeywordONE{thm}\isamarkupfalse%
\ rkx{\isacharunderscore}{\kern0pt}negE%
\isanewline%
}%
\SNIP{Hybrids-Paper-Statements:thm:rkx-negE+1-1}{%
\isa{{\isasymlbrakk}\isaconst{sri{\isacharunderscore}{\kern0pt}host}\ \isavar{slt}\ \isavar{sR}\ \isavar{E}\ \isavar{ar}\ \isavar{lv}\ \isavar{ante}\ \isavar{X}{\isacharsemicolon}{\kern0pt}\ \isavar{P}\ {\isasymC}{\isasymlbrakk}\isavar{{\isasymGamma}}\ {\isasymturnstile}\ \isactrlbold {\isasymnot}\isavar{a}{\isasymrbrakk}{\isacharsemicolon}{\kern0pt}\ \isavar{P}\ {\isasymC}{\isasymlbrakk}\isavar{{\isasymGamma}}\ {\isasymturnstile}\ \isavar{a}{\isasymrbrakk}{\isacharsemicolon}{\kern0pt}\ \isaconst{wftx}\ \isavar{E}\ \isavar{c}{\isasymrbrakk}\ {\isasymLongrightarrow}\ \isaconst{sri{\isacharunderscore}{\kern0pt}host{\isachardot}{\kern0pt}sri{\isacharunderscore}{\kern0pt}dx}\ \isavar{E}\ \isavar{P}\ \isavar{{\isasymGamma}}\ \isavar{c}}%
}%
\SNIP{Hybrids-Paper-Statements:thm:rkx-not-allE+1-0}{%
\isakeywordONE{thm}\isamarkupfalse%
\ rkx{\isacharunderscore}{\kern0pt}not{\isacharunderscore}{\kern0pt}allE%
\isanewline%
}%
\SNIP{Hybrids-Paper-Statements:thm:rkx-not-allE+1-1}{%
\isa{{\isasymlbrakk}\isaconst{sri{\isacharunderscore}{\kern0pt}host}\ \isavar{slt}\ \isavar{sR}\ \isavar{E}\ \isavar{ar}\ \isavar{lv}\ \isavar{ante}\ \isavar{X}{\isacharsemicolon}{\kern0pt}\ \isavar{P}\ {\isasymC}{\isasymlbrakk}\isavar{{\isasymGamma}}\ {\isasymturnstile}\ \isactrlbold {\isasymnot}\isactrlbold A\ \isactrlbold {\isasymcdot}\ \isavar{f}{\isasymrbrakk}{\isacharsemicolon}{\kern0pt}\ \isavar{P}\ {\isasymC}{\isasymlbrakk}\isactrlbold v\isactrlsub {\isadigit{0}}\ \isactrlbold N\ {\isasymtriangleright}\ \isactrlbold {\isasymnot}{\isacharparenleft}{\kern0pt}{\isasymupharpoonleft}\isavar{f}{\isacharparenright}{\kern0pt}\ \isactrlbold {\isasymcdot}\ \isactrlbold v\isactrlsub {\isadigit{0}}\ {\isasymtriangleright}\ {\isasymupharpoonleft}\isavar{{\isasymGamma}}\ {\isasymturnstile}\ {\isasymupharpoonleft}\isavar{c}{\isasymrbrakk}{\isasymrbrakk}\ {\isasymLongrightarrow}\ \isaconst{sri{\isacharunderscore}{\kern0pt}host{\isachardot}{\kern0pt}sri{\isacharunderscore}{\kern0pt}dx}\ \isavar{E}\ \isavar{P}\ \isavar{{\isasymGamma}}\ \isavar{c}}%
}%
\SNIP{Hybrids-Paper-Statements:thm:rkx-not-allI+1-0}{%
\isakeywordONE{thm}\isamarkupfalse%
\ rkx{\isacharunderscore}{\kern0pt}not{\isacharunderscore}{\kern0pt}allI%
\isanewline%
}%
\SNIP{Hybrids-Paper-Statements:thm:rkx-not-allI+1-1}{%
\isa{{\isasymlbrakk}\isaconst{sri{\isacharunderscore}{\kern0pt}host}\ \isavar{slt}\ \isavar{sR}\ \isavar{E}\ \isavar{ar}\ \isavar{lv}\ \isavar{ante}\ \isavar{X}{\isacharsemicolon}{\kern0pt}\ \isavar{P}\ {\isasymC}{\isasymlbrakk}\isavar{{\isasymGamma}}\ {\isasymturnstile}\ \isactrlbold {\isasymnot}\isavar{f}\ \isactrlbold {\isasymcdot}\ \isavar{a}{\isasymrbrakk}{\isacharsemicolon}{\kern0pt}\ \isavar{P}\ {\isasymC}{\isasymlbrakk}\isavar{{\isasymGamma}}\ {\isasymturnstile}\ \isavar{a}\ \isactrlbold N{\isasymrbrakk}{\isasymrbrakk}\ {\isasymLongrightarrow}\ \isaconst{sri{\isacharunderscore}{\kern0pt}host{\isachardot}{\kern0pt}sri{\isacharunderscore}{\kern0pt}dx}\ \isavar{E}\ \isavar{P}\ \isavar{{\isasymGamma}}\ {\isacharparenleft}{\kern0pt}\isactrlbold {\isasymnot}\isactrlbold A\ \isactrlbold {\isasymcdot}\ \isavar{f}{\isacharparenright}{\kern0pt}}%
}%
\SNIP{Hybrids-Paper-Statements:thm:rkx-sub1+1-0}{%
\isakeywordONE{thm}\isamarkupfalse%
\ rkx{\isacharunderscore}{\kern0pt}sub{\isadigit{1}}%
\isanewline%
}%
\SNIP{Hybrids-Paper-Statements:thm:rkx-sub1+1-1}{%
\isa{{\isasymlbrakk}\isaconst{sri{\isacharunderscore}{\kern0pt}host}\ \isavar{slt}\ \isavar{sR}\ \isavar{E}\ \isavar{ar}\ \isavar{lv}\ \isavar{ante}\ \isavar{X}{\isacharsemicolon}{\kern0pt}\ \isavar{P}\ {\isasymC}{\isasymlbrakk}\isavar{{\isasymGamma}}\ {\isasymturnstile}\ \isavar{c}{\isasymrbrakk}{\isacharsemicolon}{\kern0pt}\ \isaconst{wfcW}\ {\isacharparenleft}{\kern0pt}\isaconst{wftx}\ \isavar{E}{\isacharparenright}{\kern0pt}\ \isavar{{\isasymGamma}}{\isacharsemicolon}{\kern0pt}\ \isaconst{wftx}\ \isavar{E}\ \isavar{c}{\isacharsemicolon}{\kern0pt}\ \isaconst{wftx}\ \isavar{E}\ \isavar{s}{\isasymrbrakk}\ {\isasymLongrightarrow}\ \isaconst{sri{\isacharunderscore}{\kern0pt}host{\isachardot}{\kern0pt}sri{\isacharunderscore}{\kern0pt}dx}\ \isavar{E}\ \isavar{P}\ {\isacharparenleft}{\kern0pt}{\isacharbrackleft}{\kern0pt}\isavar{v}{\isasymZpinj}\isavar{s}{\isacharbrackright}{\kern0pt}\isavar{{\isasymGamma}}{\isacharparenright}{\kern0pt}\ {\isacharparenleft}{\kern0pt}{\isacharbrackleft}{\kern0pt}\isavar{v}{\isasymZpinj}\isavar{s}{\isacharbrackright}{\kern0pt}\isavar{c}{\isacharparenright}{\kern0pt}}%
}%
\SNIP{Hybrids-Paper-Statements:thm:rkx-suc-TE+1-0}{%
\isakeywordONE{thm}\isamarkupfalse%
\ rkx{\isacharunderscore}{\kern0pt}suc{\isacharunderscore}{\kern0pt}TE%
\isanewline%
}%
\SNIP{Hybrids-Paper-Statements:thm:rkx-suc-TE+1-1}{%
\isa{{\isasymlbrakk}\isaconst{sri{\isacharunderscore}{\kern0pt}host}\ \isavar{slt}\ \isavar{sR}\ \isavar{E}\ \isavar{ar}\ \isavar{lv}\ \isavar{ante}\ \isavar{X}{\isacharsemicolon}{\kern0pt}\ \isavar{P}\ {\isasymC}{\isasymlbrakk}\isavar{{\isasymGamma}}\ {\isasymturnstile}\ \isactrlbold S\ \isavar{a}\ \isactrlbold N{\isasymrbrakk}{\isasymrbrakk}\ {\isasymLongrightarrow}\ \isaconst{sri{\isacharunderscore}{\kern0pt}host{\isachardot}{\kern0pt}sri{\isacharunderscore}{\kern0pt}dx}\ \isavar{E}\ \isavar{P}\ \isavar{{\isasymGamma}}\ {\isacharparenleft}{\kern0pt}\isavar{a}\ \isactrlbold N{\isacharparenright}{\kern0pt}}%
}%
\SNIP{Hybrids-Paper-Statements:thm:rkx-suc-TI+1-0}{%
\isakeywordONE{thm}\isamarkupfalse%
\ rkx{\isacharunderscore}{\kern0pt}suc{\isacharunderscore}{\kern0pt}TI%
\isanewline%
}%
\SNIP{Hybrids-Paper-Statements:thm:rkx-suc-TI+1-1}{%
\isa{{\isasymlbrakk}\isaconst{sri{\isacharunderscore}{\kern0pt}host}\ \isavar{slt}\ \isavar{sR}\ \isavar{E}\ \isavar{ar}\ \isavar{lv}\ \isavar{ante}\ \isavar{X}{\isacharsemicolon}{\kern0pt}\ \isavar{P}\ {\isasymC}{\isasymlbrakk}\isavar{{\isasymGamma}}\ {\isasymturnstile}\ \isavar{a}\ \isactrlbold N{\isasymrbrakk}{\isasymrbrakk}\ {\isasymLongrightarrow}\ \isaconst{sri{\isacharunderscore}{\kern0pt}host{\isachardot}{\kern0pt}sri{\isacharunderscore}{\kern0pt}dx}\ \isavar{E}\ \isavar{P}\ \isavar{{\isasymGamma}}\ {\isacharparenleft}{\kern0pt}\isactrlbold S\ \isavar{a}\ \isactrlbold N{\isacharparenright}{\kern0pt}}%
}%
\SNIP{Hybrids-Paper-Statements:thm:rkx-suc-eqE+1-0}{%
\isakeywordONE{thm}\isamarkupfalse%
\ rkx{\isacharunderscore}{\kern0pt}suc{\isacharunderscore}{\kern0pt}eqE%
\isanewline%
}%
\SNIP{Hybrids-Paper-Statements:thm:rkx-suc-eqE+1-1}{%
\isa{{\isasymlbrakk}\isaconst{sri{\isacharunderscore}{\kern0pt}host}\ \isavar{slt}\ \isavar{sR}\ \isavar{E}\ \isavar{ar}\ \isavar{lv}\ \isavar{ante}\ \isavar{X}{\isacharsemicolon}{\kern0pt}\ \isavar{P}\ {\isasymC}{\isasymlbrakk}\isavar{{\isasymGamma}}\ {\isasymturnstile}\ \isactrlbold S\ \isavar{a}\ \isactrlbold {\isacharequal}{\kern0pt}\ \isactrlbold S\ \isavar{b}{\isasymrbrakk}{\isasymrbrakk}\ {\isasymLongrightarrow}\ \isaconst{sri{\isacharunderscore}{\kern0pt}host{\isachardot}{\kern0pt}sri{\isacharunderscore}{\kern0pt}dx}\ \isavar{E}\ \isavar{P}\ \isavar{{\isasymGamma}}\ {\isacharparenleft}{\kern0pt}\isavar{a}\ \isactrlbold {\isacharequal}{\kern0pt}\ \isavar{b}{\isacharparenright}{\kern0pt}}%
}%
\SNIP{Hybrids-Paper-Statements:thm:rkx-suc-ne0+1-0}{%
\isakeywordONE{thm}\isamarkupfalse%
\ rkx{\isacharunderscore}{\kern0pt}suc{\isacharunderscore}{\kern0pt}ne{\isadigit{0}}%
\isanewline%
}%
\SNIP{Hybrids-Paper-Statements:thm:rkx-suc-ne0+1-1}{%
\isa{{\isasymlbrakk}\isaconst{sri{\isacharunderscore}{\kern0pt}host}\ \isavar{slt}\ \isavar{sR}\ \isavar{E}\ \isavar{ar}\ \isavar{lv}\ \isavar{ante}\ \isavar{X}{\isacharsemicolon}{\kern0pt}\ \isavar{P}\ {\isasymC}{\isasymlbrakk}\isavar{{\isasymGamma}}\ {\isasymturnstile}\ \isavar{a}\ \isactrlbold N{\isasymrbrakk}{\isasymrbrakk}\ {\isasymLongrightarrow}\ \isaconst{sri{\isacharunderscore}{\kern0pt}host{\isachardot}{\kern0pt}sri{\isacharunderscore}{\kern0pt}dx}\ \isavar{E}\ \isavar{P}\ \isavar{{\isasymGamma}}\ {\isacharparenleft}{\kern0pt}\isactrlbold S\ \isavar{a}\ \isactrlbold {\isasymnoteq}\ \isactrlbold {\isadigit{0}}{\isacharparenright}{\kern0pt}}%
}%
\SNIP{Hybrids-Paper-Statements:thm:rkx-suc-neE+1-0}{%
\isakeywordONE{thm}\isamarkupfalse%
\ rkx{\isacharunderscore}{\kern0pt}suc{\isacharunderscore}{\kern0pt}neE%
\isanewline%
}%
\SNIP{Hybrids-Paper-Statements:thm:rkx-suc-neE+1-1}{%
\isa{{\isasymlbrakk}\isaconst{sri{\isacharunderscore}{\kern0pt}host}\ \isavar{slt}\ \isavar{sR}\ \isavar{E}\ \isavar{ar}\ \isavar{lv}\ \isavar{ante}\ \isavar{X}{\isacharsemicolon}{\kern0pt}\ \isavar{P}\ {\isasymC}{\isasymlbrakk}\isavar{{\isasymGamma}}\ {\isasymturnstile}\ \isactrlbold S\ \isavar{a}\ \isactrlbold {\isasymnoteq}\ \isactrlbold S\ \isavar{b}{\isasymrbrakk}{\isasymrbrakk}\ {\isasymLongrightarrow}\ \isaconst{sri{\isacharunderscore}{\kern0pt}host{\isachardot}{\kern0pt}sri{\isacharunderscore}{\kern0pt}dx}\ \isavar{E}\ \isavar{P}\ \isavar{{\isasymGamma}}\ {\isacharparenleft}{\kern0pt}\isavar{a}\ \isactrlbold {\isasymnoteq}\ \isavar{b}{\isacharparenright}{\kern0pt}}%
}%
\SNIP{Hybrids-Paper-Statements:thm:rkx-suc-neI+1-0}{%
\isakeywordONE{thm}\isamarkupfalse%
\ rkx{\isacharunderscore}{\kern0pt}suc{\isacharunderscore}{\kern0pt}neI%
\isanewline%
}%
\SNIP{Hybrids-Paper-Statements:thm:rkx-suc-neI+1-1}{%
\isa{{\isasymlbrakk}\isaconst{sri{\isacharunderscore}{\kern0pt}host}\ \isavar{slt}\ \isavar{sR}\ \isavar{E}\ \isavar{ar}\ \isavar{lv}\ \isavar{ante}\ \isavar{X}{\isacharsemicolon}{\kern0pt}\ \isavar{P}\ {\isasymC}{\isasymlbrakk}\isavar{{\isasymGamma}}\ {\isasymturnstile}\ \isavar{a}\ \isactrlbold {\isasymnoteq}\ \isavar{b}{\isasymrbrakk}{\isasymrbrakk}\ {\isasymLongrightarrow}\ \isaconst{sri{\isacharunderscore}{\kern0pt}host{\isachardot}{\kern0pt}sri{\isacharunderscore}{\kern0pt}dx}\ \isavar{E}\ \isavar{P}\ \isavar{{\isasymGamma}}\ {\isacharparenleft}{\kern0pt}\isactrlbold S\ \isavar{a}\ \isactrlbold {\isasymnoteq}\ \isactrlbold S\ \isavar{b}{\isacharparenright}{\kern0pt}}%
}%
\SNIP{Hybrids-Paper-Statements:thm:rkx-true-eqI+1-0}{%
\isakeywordONE{thm}\isamarkupfalse%
\ rkx{\isacharunderscore}{\kern0pt}true{\isacharunderscore}{\kern0pt}eqI%
\isanewline%
}%
\SNIP{Hybrids-Paper-Statements:thm:rkx-true-eqI+1-1}{%
\isa{{\isasymlbrakk}\isaconst{sri{\isacharunderscore}{\kern0pt}host}\ \isavar{slt}\ \isavar{sR}\ \isavar{E}\ \isavar{ar}\ \isavar{lv}\ \isavar{ante}\ \isavar{X}{\isacharsemicolon}{\kern0pt}\ \isavar{P}\ {\isasymC}{\isasymlbrakk}\isavar{{\isasymGamma}}\ {\isasymturnstile}\ \isavar{a}{\isasymrbrakk}{\isasymrbrakk}\ {\isasymLongrightarrow}\ \isaconst{sri{\isacharunderscore}{\kern0pt}host{\isachardot}{\kern0pt}sri{\isacharunderscore}{\kern0pt}dx}\ \isavar{E}\ \isavar{P}\ \isavar{{\isasymGamma}}\ {\isacharparenleft}{\kern0pt}\isavar{a}\ \isactrlbold {\isacharequal}{\kern0pt}\ \isactrlbold n{\isadigit{1}}{\isacharparenright}{\kern0pt}}%
}%
\SNIP{Hybrids-Paper-Statements:thm:rkx-wk1+1-0}{%
\isakeywordONE{thm}\isamarkupfalse%
\ rkx{\isacharunderscore}{\kern0pt}wk{\isadigit{1}}%
\isanewline%
}%
\SNIP{Hybrids-Paper-Statements:thm:rkx-wk1+1-1}{%
\isa{{\isasymlbrakk}\isaconst{sri{\isacharunderscore}{\kern0pt}host}\ \isavar{slt}\ \isavar{sR}\ \isavar{E}\ \isavar{ar}\ \isavar{lv}\ \isavar{ante}\ \isavar{X}{\isacharsemicolon}{\kern0pt}\ \isavar{P}\ {\isasymC}{\isasymlbrakk}\isavar{{\isasymGamma}}\ {\isasymturnstile}\ \isavar{c}{\isasymrbrakk}{\isasymrbrakk}\ {\isasymLongrightarrow}\ \isaconst{sri{\isacharunderscore}{\kern0pt}host{\isachardot}{\kern0pt}sri{\isacharunderscore}{\kern0pt}dx}\ \isavar{E}\ \isavar{P}\ {\isacharparenleft}{\kern0pt}\isavar{a}\ {\isasymtriangleright}\ \isavar{{\isasymGamma}}{\isacharparenright}{\kern0pt}\ \isavar{c}}%
}%
\SNIP{Hybrids-Paper-Statements:thm:sri-F-no-hstep+1-0}{%
\isakeywordONE{thm}\isamarkupfalse%
\ sri{\isacharunderscore}{\kern0pt}F{\isacharunderscore}{\kern0pt}no{\isacharunderscore}{\kern0pt}hstep%
\isanewline%
}%
\SNIP{Hybrids-Paper-Statements:thm:sri-F-no-hstep+1-1}{%
\isa{{\isasymlbrakk}\isaconst{sri{\isacharunderscore}{\kern0pt}host}\ \isavar{slt}\ \isavar{sR}\ \isavar{E}\ \isavar{ar}\ \isavar{lv}\ \isavar{ante}\ \isavar{X}{\isacharsemicolon}{\kern0pt}\ \isavar{k}\ {\isasymin}\ \isavar{E}{\isasymrbrakk}\ {\isasymLongrightarrow}\ {\isasymnot}\ \isaconst{hstepx}\ \isavar{E}\ {\isacharparenleft}{\kern0pt}\isaconst{sri{\isacharunderscore}{\kern0pt}F}\ \isavar{k}\ \isavar{ts}\ \isavar{b}{\isacharparenright}{\kern0pt}\ \isavar{c{\isacharprime}{\kern0pt}}}%
}%
\SNIP{Hybrids-Paper-Statements:thm:sri-Kmono+1-0}{%
\isakeywordONE{thm}\isamarkupfalse%
\ sri{\isacharunderscore}{\kern0pt}Kmono%
\isanewline%
}%
\SNIP{Hybrids-Paper-Statements:thm:sri-Kmono+1-1}{%
\isa{{\isasymlbrakk}\isaconst{sri{\isacharunderscore}{\kern0pt}host}\ \isavar{slt}\ \isavar{sR}\ \isavar{E}\ \isavar{ar}\ \isavar{lv}\ \isavar{ante}\ \isavar{X}{\isacharsemicolon}{\kern0pt}\ {\isasymAnd}\isabound{j}{\isachardot}{\kern0pt}\ \isavar{Kp}\ \isabound{j}\ {\isasymLongrightarrow}\ \isavar{Kp{\isacharprime}{\kern0pt}}\ \isabound{j}{\isacharsemicolon}{\kern0pt}\ \isaconst{sri{\isacharunderscore}{\kern0pt}host{\isachardot}{\kern0pt}rkh}\ \isavar{E}\ \isavar{ar}\ \isavar{lv}\ \isavar{ante}\ \isavar{X}\ \isavar{bnd}\ \isavar{L}\ \isavar{Kp}\ \isavar{s}\ \isavar{t}\ \isavar{w}{\isasymrbrakk}\ {\isasymLongrightarrow}\ \isaconst{sri{\isacharunderscore}{\kern0pt}host{\isachardot}{\kern0pt}rkh}\ \isavar{E}\ \isavar{ar}\ \isavar{lv}\ \isavar{ante}\ \isavar{X}\ \isavar{bnd}\ \isavar{L}\ \isavar{Kp{\isacharprime}{\kern0pt}}\ \isavar{s}\ \isavar{t}\ \isavar{w}\isasep\isanewline%
}%
\SNIP{Hybrids-Paper-Statements:thm:sri-Kmono+1-2}{%
{\isasymlbrakk}\isaconst{sri{\isacharunderscore}{\kern0pt}host}\ \isavar{slt}\ \isavar{sR}\ \isavar{E}\ \isavar{ar}\ \isavar{lv}\ \isavar{ante}\ \isavar{X}{\isacharsemicolon}{\kern0pt}\ {\isasymAnd}\isabound{j}{\isachardot}{\kern0pt}\ \isavar{Kp}\ \isabound{j}\ {\isasymLongrightarrow}\ \isavar{Kp{\isacharprime}{\kern0pt}}\ \isabound{j}{\isacharsemicolon}{\kern0pt}\ \isaconst{sri{\isacharunderscore}{\kern0pt}host{\isachardot}{\kern0pt}rko}\ \isavar{E}\ \isavar{ar}\ \isavar{lv}\ \isavar{ante}\ \isavar{X}\ \isavar{bnd}\ \isavar{L}\ \isavar{Kp}\ \isavar{s}\ \isavar{t}\ \isavar{r}{\isasymrbrakk}\ {\isasymLongrightarrow}\ \isaconst{sri{\isacharunderscore}{\kern0pt}host{\isachardot}{\kern0pt}rko}\ \isavar{E}\ \isavar{ar}\ \isavar{lv}\ \isavar{ante}\ \isavar{X}\ \isavar{bnd}\ \isavar{L}\ \isavar{Kp{\isacharprime}{\kern0pt}}\ \isavar{s}\ \isavar{t}\ \isavar{r}}%
}%
\SNIP{Hybrids-Paper-Statements:thm:sri-L-up+1-0}{%
\isakeywordONE{thm}\isamarkupfalse%
\ sri{\isacharunderscore}{\kern0pt}L{\isacharunderscore}{\kern0pt}up%
\isanewline%
}%
\SNIP{Hybrids-Paper-Statements:thm:sri-L-up+1-1}{%
\isa{{\isasymlbrakk}\isaconst{sri{\isacharunderscore}{\kern0pt}host}\ \isavar{slt}\ \isavar{sR}\ \isavar{E}\ \isavar{ar}\ \isavar{lv}\ \isavar{ante}\ \isavar{X}{\isacharsemicolon}{\kern0pt}\ \isaconst{sri{\isacharunderscore}{\kern0pt}host{\isachardot}{\kern0pt}sri{\isacharunderscore}{\kern0pt}L}\ \isavar{slt}\ \isavar{E}\ \isavar{ar}\ \isavar{lv}\ \isavar{ante}\ \isavar{X}\ \isavar{bnd}\ \isavar{l}\ \isavar{{\isasymphi}}{\isasymrbrakk}\ {\isasymLongrightarrow}\ {\isasymexists}\isabound{s}{\isachardot}{\kern0pt}\ \isaconst{sri{\isacharunderscore}{\kern0pt}host{\isachardot}{\kern0pt}rko}\ \isavar{E}\ \isavar{ar}\ \isavar{lv}\ \isavar{ante}\ \isavar{X}\ \isavar{bnd}\ {\isacharparenleft}{\kern0pt}\isaconst{sri{\isacharunderscore}{\kern0pt}host{\isachardot}{\kern0pt}sri{\isacharunderscore}{\kern0pt}L}\ \isavar{slt}\ \isavar{E}\ \isavar{ar}\ \isavar{lv}\ \isavar{ante}\ \isavar{X}\ \isavar{bnd}{\isacharparenright}{\kern0pt}\ {\isacharparenleft}{\kern0pt}{\isasymlambda}{\isacharunderscore}{\kern0pt}{\isachardot}{\kern0pt}\ \isaconst{True}{\isacharparenright}{\kern0pt}\ \isabound{s}\ \isavar{{\isasymphi}}\ {\isasymlbrace}\isaconst{True}{\isasymrbrace}}%
}%
\SNIP{Hybrids-Paper-Statements:thm:sri-L-upO+1-0}{%
\isakeywordONE{thm}\isamarkupfalse%
\ sri{\isacharunderscore}{\kern0pt}L{\isacharunderscore}{\kern0pt}upO%
\isanewline%
}%
\SNIP{Hybrids-Paper-Statements:thm:sri-L-upO+1-1}{%
\isa{{\isasymlbrakk}\isaconst{sri{\isacharunderscore}{\kern0pt}host}\ \isavar{slt}\ \isavar{sR}\ \isavar{E}\ \isavar{ar}\ \isavar{lv}\ \isavar{ante}\ \isavar{X}{\isacharsemicolon}{\kern0pt}\ \isaconst{sri{\isacharunderscore}{\kern0pt}host{\isachardot}{\kern0pt}sri{\isacharunderscore}{\kern0pt}LO}\ \isavar{E}\ \isavar{ar}\ \isavar{lv}\ \isavar{ante}\ \isavar{X}\ \isavar{bnd}\ \isavar{l}\ \isavar{{\isasymphi}}{\isasymrbrakk}\ {\isasymLongrightarrow}\ {\isasymexists}\isabound{s}{\isachardot}{\kern0pt}\ \isaconst{sri{\isacharunderscore}{\kern0pt}host{\isachardot}{\kern0pt}rko}\ \isavar{E}\ \isavar{ar}\ \isavar{lv}\ \isavar{ante}\ \isavar{X}\ \isavar{bnd}\ {\isacharparenleft}{\kern0pt}\isaconst{sri{\isacharunderscore}{\kern0pt}host{\isachardot}{\kern0pt}sri{\isacharunderscore}{\kern0pt}LO}\ \isavar{E}\ \isavar{ar}\ \isavar{lv}\ \isavar{ante}\ \isavar{X}\ \isavar{bnd}{\isacharparenright}{\kern0pt}\ {\isacharparenleft}{\kern0pt}{\isasymlambda}{\isacharunderscore}{\kern0pt}{\isachardot}{\kern0pt}\ \isaconst{True}{\isacharparenright}{\kern0pt}\ \isabound{s}\ \isavar{{\isasymphi}}\ {\isasymlbrace}\isaconst{True}{\isasymrbrace}}%
}%
\SNIP{Hybrids-Paper-Statements:thm:sri-Lcong+1-0}{%
\isakeywordONE{thm}\isamarkupfalse%
\ sri{\isacharunderscore}{\kern0pt}Lcong%
\isanewline%
}%
\SNIP{Hybrids-Paper-Statements:thm:sri-Lcong+1-1}{%
\isa{{\isasymlbrakk}\isaconst{sri{\isacharunderscore}{\kern0pt}host}\ \isavar{slt}\ \isavar{sR}\ \isavar{E}\ \isavar{ar}\ \isavar{lv}\ \isavar{ante}\ \isavar{X}{\isacharsemicolon}{\kern0pt}\ {\isasymAnd}\isabound{j}\ \isabound{{\isasymphi}}{\isachardot}{\kern0pt}\ \isavar{Kp}\ \isabound{j}\ {\isasymLongrightarrow}\ \isavar{L}\ {\isacharparenleft}{\kern0pt}\isavar{lv}\ \isabound{j}{\isacharparenright}{\kern0pt}\ \isabound{{\isasymphi}}\ {\isacharequal}{\kern0pt}\ \isavar{L{\isacharprime}{\kern0pt}}\ {\isacharparenleft}{\kern0pt}\isavar{lv}\ \isabound{j}{\isacharparenright}{\kern0pt}\ \isabound{{\isasymphi}}{\isacharsemicolon}{\kern0pt}\ \isaconst{sri{\isacharunderscore}{\kern0pt}host{\isachardot}{\kern0pt}rkh}\ \isavar{E}\ \isavar{ar}\ \isavar{lv}\ \isavar{ante}\ \isavar{X}\ \isavar{bnd}\ \isavar{L}\ \isavar{Kp}\ \isavar{s}\ \isavar{t}\ \isavar{w}{\isasymrbrakk}\ {\isasymLongrightarrow}\ \isaconst{sri{\isacharunderscore}{\kern0pt}host{\isachardot}{\kern0pt}rkh}\ \isavar{E}\ \isavar{ar}\ \isavar{lv}\ \isavar{ante}\ \isavar{X}\ \isavar{bnd}\ \isavar{L{\isacharprime}{\kern0pt}}\ \isavar{Kp}\ \isavar{s}\ \isavar{t}\ \isavar{w}\isasep\isanewline%
}%
\SNIP{Hybrids-Paper-Statements:thm:sri-Lcong+1-2}{%
{\isasymlbrakk}\isaconst{sri{\isacharunderscore}{\kern0pt}host}\ \isavar{slt}\ \isavar{sR}\ \isavar{E}\ \isavar{ar}\ \isavar{lv}\ \isavar{ante}\ \isavar{X}{\isacharsemicolon}{\kern0pt}\ {\isasymAnd}\isabound{j}\ \isabound{{\isasymphi}}{\isachardot}{\kern0pt}\ \isavar{Kp}\ \isabound{j}\ {\isasymLongrightarrow}\ \isavar{L}\ {\isacharparenleft}{\kern0pt}\isavar{lv}\ \isabound{j}{\isacharparenright}{\kern0pt}\ \isabound{{\isasymphi}}\ {\isacharequal}{\kern0pt}\ \isavar{L{\isacharprime}{\kern0pt}}\ {\isacharparenleft}{\kern0pt}\isavar{lv}\ \isabound{j}{\isacharparenright}{\kern0pt}\ \isabound{{\isasymphi}}{\isacharsemicolon}{\kern0pt}\ \isaconst{sri{\isacharunderscore}{\kern0pt}host{\isachardot}{\kern0pt}rko}\ \isavar{E}\ \isavar{ar}\ \isavar{lv}\ \isavar{ante}\ \isavar{X}\ \isavar{bnd}\ \isavar{L}\ \isavar{Kp}\ \isavar{s}\ \isavar{t}\ \isavar{r}{\isasymrbrakk}\ {\isasymLongrightarrow}\ \isaconst{sri{\isacharunderscore}{\kern0pt}host{\isachardot}{\kern0pt}rko}\ \isavar{E}\ \isavar{ar}\ \isavar{lv}\ \isavar{ante}\ \isavar{X}\ \isavar{bnd}\ \isavar{L{\isacharprime}{\kern0pt}}\ \isavar{Kp}\ \isavar{s}\ \isavar{t}\ \isavar{r}}%
}%
\SNIP{Hybrids-Paper-Statements:thm:sri-T-up+1-0}{%
\isakeywordONE{thm}\isamarkupfalse%
\ sri{\isacharunderscore}{\kern0pt}T{\isacharunderscore}{\kern0pt}up%
\isanewline%
}%
\SNIP{Hybrids-Paper-Statements:thm:sri-T-up+1-1}{%
\isa{{\isasymlbrakk}\isaconst{sri{\isacharunderscore}{\kern0pt}host}\ \isavar{slt}\ \isavar{sR}\ \isavar{E}\ \isavar{ar}\ \isavar{lv}\ \isavar{ante}\ \isavar{X}{\isacharsemicolon}{\kern0pt}\ \isaconst{sri{\isacharunderscore}{\kern0pt}host{\isachardot}{\kern0pt}sri{\isacharunderscore}{\kern0pt}T}\ \isavar{slt}\ \isavar{E}\ \isavar{ar}\ \isavar{lv}\ \isavar{ante}\ \isavar{X}\ \isavar{bnd}\ \isavar{lam}\ \isavar{{\isasympsi}}{\isasymrbrakk}\ {\isasymLongrightarrow}\ {\isasymexists}\isabound{s}{\isachardot}{\kern0pt}\ \isaconst{sri{\isacharunderscore}{\kern0pt}host{\isachardot}{\kern0pt}rko}\ \isavar{E}\ \isavar{ar}\ \isavar{lv}\ \isavar{ante}\ \isavar{X}\ \isavar{bnd}\ {\isacharparenleft}{\kern0pt}\isaconst{sri{\isacharunderscore}{\kern0pt}host{\isachardot}{\kern0pt}sri{\isacharunderscore}{\kern0pt}L}\ \isavar{slt}\ \isavar{E}\ \isavar{ar}\ \isavar{lv}\ \isavar{ante}\ \isavar{X}\ \isavar{bnd}{\isacharparenright}{\kern0pt}\ {\isacharparenleft}{\kern0pt}{\isasymlambda}{\isacharunderscore}{\kern0pt}{\isachardot}{\kern0pt}\ \isaconst{True}{\isacharparenright}{\kern0pt}\ \isabound{s}\ \isavar{{\isasympsi}}\ {\isasymlbrace}\isaconst{True}{\isasymrbrace}}%
}%
\SNIP{Hybrids-Paper-Statements:thm:sri-ante-eq+1-0}{%
\isakeywordONE{thm}\isamarkupfalse%
\ sri{\isacharunderscore}{\kern0pt}ante{\isacharunderscore}{\kern0pt}eq%
\isanewline%
}%
\SNIP{Hybrids-Paper-Statements:thm:sri-ante-eq+1-1}{%
\isa{{\isasymlbrakk}\isaconst{sri{\isacharunderscore}{\kern0pt}host}\ \isavar{slt}\ \isavar{sR}\ \isavar{E}\ \isavar{ar}\ \isavar{lv}\ \isavar{ante}\ \isavar{X}{\isacharsemicolon}{\kern0pt}\ \isavar{k}\ {\isasymin}\ \isavar{E}{\isacharsemicolon}{\kern0pt}\ \isaconst{length}\ \isavar{ss}\ {\isacharequal}{\kern0pt}\ \isavar{ar}\ \isavar{k}{\isacharsemicolon}{\kern0pt}\ \isaconst{list{\isacharunderscore}{\kern0pt}all{\isadigit{2}}}\ {\isacharparenleft}{\kern0pt}{\isasymlambda}\isabound{s}\ \isabound{t}{\isachardot}{\kern0pt}\ \isaconst{prf{\isacharunderscore}{\kern0pt}derives{\isachardot}{\kern0pt}entails}\ {\isacharparenleft}{\kern0pt}\isaconst{sri{\isacharunderscore}{\kern0pt}host{\isachardot}{\kern0pt}sri{\isacharunderscore}{\kern0pt}derives}\ \isavar{E}\ \isavar{ar}\ \isavar{ante}\ \isavar{X}\ \isavar{bnd}{\isacharparenright}{\kern0pt}\ \isavar{{\isasymGamma}}\ {\isacharparenleft}{\kern0pt}\isabound{s}\ \isactrlbold {\isacharequal}{\kern0pt}\ \isabound{t}{\isacharparenright}{\kern0pt}{\isacharparenright}{\kern0pt}\ \isavar{ss}\ \isavar{ts}{\isacharsemicolon}{\kern0pt}\ \isaconst{prf{\isacharunderscore}{\kern0pt}derives{\isachardot}{\kern0pt}entails}\ {\isacharparenleft}{\kern0pt}\isaconst{sri{\isacharunderscore}{\kern0pt}host{\isachardot}{\kern0pt}sri{\isacharunderscore}{\kern0pt}derives}\ \isavar{E}\ \isavar{ar}\ \isavar{ante}\ \isavar{X}\ \isavar{bnd}{\isacharparenright}{\kern0pt}\ \isavar{{\isasymGamma}}\ {\isacharparenleft}{\kern0pt}\isavar{ante}\ \isavar{k}\ \isavar{ss}{\isacharparenright}{\kern0pt}{\isasymrbrakk}\ {\isasymLongrightarrow}\ \isaconst{prf{\isacharunderscore}{\kern0pt}derives{\isachardot}{\kern0pt}entails}\ {\isacharparenleft}{\kern0pt}\isaconst{sri{\isacharunderscore}{\kern0pt}host{\isachardot}{\kern0pt}sri{\isacharunderscore}{\kern0pt}derives}\ \isavar{E}\ \isavar{ar}\ \isavar{ante}\ \isavar{X}\ \isavar{bnd}{\isacharparenright}{\kern0pt}\ \isavar{{\isasymGamma}}\ {\isacharparenleft}{\kern0pt}\isavar{ante}\ \isavar{k}\ \isavar{ts}{\isacharparenright}{\kern0pt}}%
}%
\SNIP{Hybrids-Paper-Statements:thm:sri-ante-eq1+1-0}{%
\isakeywordONE{thm}\isamarkupfalse%
\ sri{\isacharunderscore}{\kern0pt}ante{\isacharunderscore}{\kern0pt}eq{\isadigit{1}}%
\isanewline%
}%
\SNIP{Hybrids-Paper-Statements:thm:sri-ante-eq1+1-1}{%
\isa{{\isasymlbrakk}\isaconst{sri{\isacharunderscore}{\kern0pt}host}\ \isavar{slt}\ \isavar{sR}\ \isavar{E}\ \isavar{ar}\ \isavar{lv}\ \isavar{ante}\ \isavar{X}{\isacharsemicolon}{\kern0pt}\ \isaconst{prf{\isacharunderscore}{\kern0pt}derives{\isachardot}{\kern0pt}entails}\ {\isacharparenleft}{\kern0pt}\isaconst{sri{\isacharunderscore}{\kern0pt}host{\isachardot}{\kern0pt}sri{\isacharunderscore}{\kern0pt}derives}\ \isavar{E}\ \isavar{ar}\ \isavar{ante}\ \isavar{X}\ \isavar{bnd}{\isacharparenright}{\kern0pt}\ \isavar{{\isasymGamma}}\ {\isacharparenleft}{\kern0pt}\isavar{s}\ \isactrlbold {\isacharequal}{\kern0pt}\ \isavar{t}{\isacharparenright}{\kern0pt}{\isacharsemicolon}{\kern0pt}\ \isavar{k}\ {\isasymin}\ \isavar{E}{\isacharsemicolon}{\kern0pt}\ \isaconst{length}\ {\isacharparenleft}{\kern0pt}\isavar{pre}\ {\isacharat}{\kern0pt}\ \isavar{s}\ {\isacharhash}{\kern0pt}\ \isavar{post}{\isacharparenright}{\kern0pt}\ {\isacharequal}{\kern0pt}\ \isavar{ar}\ \isavar{k}{\isacharsemicolon}{\kern0pt}\ {\isasymforall}\isabound{u}{\isasymin}\isaconst{set}\ {\isacharparenleft}{\kern0pt}\isavar{pre}\ {\isacharat}{\kern0pt}\ \isavar{post}{\isacharparenright}{\kern0pt}{\isachardot}{\kern0pt}\ \isaconst{wftx}\ \isavar{E}\ \isabound{u}{\isacharsemicolon}{\kern0pt}\ \isaconst{prf{\isacharunderscore}{\kern0pt}derives{\isachardot}{\kern0pt}entails}\ {\isacharparenleft}{\kern0pt}\isaconst{sri{\isacharunderscore}{\kern0pt}host{\isachardot}{\kern0pt}sri{\isacharunderscore}{\kern0pt}derives}\ \isavar{E}\ \isavar{ar}\ \isavar{ante}\ \isavar{X}\ \isavar{bnd}{\isacharparenright}{\kern0pt}\ \isavar{{\isasymGamma}}\ {\isacharparenleft}{\kern0pt}\isavar{ante}\ \isavar{k}\ {\isacharparenleft}{\kern0pt}\isavar{pre}\ {\isacharat}{\kern0pt}\ \isavar{s}\ {\isacharhash}{\kern0pt}\ \isavar{post}{\isacharparenright}{\kern0pt}{\isacharparenright}{\kern0pt}{\isasymrbrakk}\ {\isasymLongrightarrow}\ \isaconst{prf{\isacharunderscore}{\kern0pt}derives{\isachardot}{\kern0pt}entails}\ {\isacharparenleft}{\kern0pt}\isaconst{sri{\isacharunderscore}{\kern0pt}host{\isachardot}{\kern0pt}sri{\isacharunderscore}{\kern0pt}derives}\ \isavar{E}\ \isavar{ar}\ \isavar{ante}\ \isavar{X}\ \isavar{bnd}{\isacharparenright}{\kern0pt}\ \isavar{{\isasymGamma}}\ {\isacharparenleft}{\kern0pt}\isavar{ante}\ \isavar{k}\ {\isacharparenleft}{\kern0pt}\isavar{pre}\ {\isacharat}{\kern0pt}\ \isavar{t}\ {\isacharhash}{\kern0pt}\ \isavar{post}{\isacharparenright}{\kern0pt}{\isacharparenright}{\kern0pt}}%
}%
\SNIP{Hybrids-Paper-Statements:thm:sri-ante-eq-gen+1-0}{%
\isakeywordONE{thm}\isamarkupfalse%
\ sri{\isacharunderscore}{\kern0pt}ante{\isacharunderscore}{\kern0pt}eq{\isacharunderscore}{\kern0pt}gen%
\isanewline%
}%
\SNIP{Hybrids-Paper-Statements:thm:sri-ante-eq-gen+1-1}{%
\isa{{\isasymlbrakk}\isaconst{sri{\isacharunderscore}{\kern0pt}host}\ \isavar{slt}\ \isavar{sR}\ \isavar{E}\ \isavar{ar}\ \isavar{lv}\ \isavar{ante}\ \isavar{X}{\isacharsemicolon}{\kern0pt}\ \isaconst{list{\isacharunderscore}{\kern0pt}all{\isadigit{2}}}\ {\isacharparenleft}{\kern0pt}{\isasymlambda}\isabound{s}\ \isabound{t}{\isachardot}{\kern0pt}\ \isaconst{prf{\isacharunderscore}{\kern0pt}derives{\isachardot}{\kern0pt}entails}\ {\isacharparenleft}{\kern0pt}\isaconst{sri{\isacharunderscore}{\kern0pt}host{\isachardot}{\kern0pt}sri{\isacharunderscore}{\kern0pt}derives}\ \isavar{E}\ \isavar{ar}\ \isavar{ante}\ \isavar{X}\ \isavar{bnd}{\isacharparenright}{\kern0pt}\ \isavar{{\isasymGamma}}\ {\isacharparenleft}{\kern0pt}\isabound{s}\ \isactrlbold {\isacharequal}{\kern0pt}\ \isabound{t}{\isacharparenright}{\kern0pt}{\isacharparenright}{\kern0pt}\ \isavar{ss}\ \isavar{ts}{\isacharsemicolon}{\kern0pt}\ \isavar{k}\ {\isasymin}\ \isavar{E}{\isacharsemicolon}{\kern0pt}\ \isaconst{length}\ \isavar{pre}\ {\isacharplus}{\kern0pt}\ \isaconst{length}\ \isavar{ss}\ {\isacharequal}{\kern0pt}\ \isavar{ar}\ \isavar{k}{\isacharsemicolon}{\kern0pt}\ {\isasymforall}\isabound{u}{\isasymin}\isaconst{set}\ \isavar{pre}{\isachardot}{\kern0pt}\ \isaconst{wftx}\ \isavar{E}\ \isabound{u}{\isacharsemicolon}{\kern0pt}\ \isaconst{prf{\isacharunderscore}{\kern0pt}derives{\isachardot}{\kern0pt}entails}\ {\isacharparenleft}{\kern0pt}\isaconst{sri{\isacharunderscore}{\kern0pt}host{\isachardot}{\kern0pt}sri{\isacharunderscore}{\kern0pt}derives}\ \isavar{E}\ \isavar{ar}\ \isavar{ante}\ \isavar{X}\ \isavar{bnd}{\isacharparenright}{\kern0pt}\ \isavar{{\isasymGamma}}\ {\isacharparenleft}{\kern0pt}\isavar{ante}\ \isavar{k}\ {\isacharparenleft}{\kern0pt}\isavar{pre}\ {\isacharat}{\kern0pt}\ \isavar{ss}{\isacharparenright}{\kern0pt}{\isacharparenright}{\kern0pt}{\isasymrbrakk}\ {\isasymLongrightarrow}\ \isaconst{prf{\isacharunderscore}{\kern0pt}derives{\isachardot}{\kern0pt}entails}\ {\isacharparenleft}{\kern0pt}\isaconst{sri{\isacharunderscore}{\kern0pt}host{\isachardot}{\kern0pt}sri{\isacharunderscore}{\kern0pt}derives}\ \isavar{E}\ \isavar{ar}\ \isavar{ante}\ \isavar{X}\ \isavar{bnd}{\isacharparenright}{\kern0pt}\ \isavar{{\isasymGamma}}\ {\isacharparenleft}{\kern0pt}\isavar{ante}\ \isavar{k}\ {\isacharparenleft}{\kern0pt}\isavar{pre}\ {\isacharat}{\kern0pt}\ \isavar{ts}{\isacharparenright}{\kern0pt}{\isacharparenright}{\kern0pt}}%
}%
\SNIP{Hybrids-Paper-Statements:thm:sri-anti+1-0}{%
\isakeywordONE{thm}\isamarkupfalse%
\ sri{\isacharunderscore}{\kern0pt}anti%
\isanewline%
}%
\SNIP{Hybrids-Paper-Statements:thm:sri-anti+1-1}{%
\isa{{\isasymlbrakk}\isaconst{sri{\isacharunderscore}{\kern0pt}host}\ \isavar{slt}\ \isavar{sR}\ \isavar{E}\ \isavar{ar}\ \isavar{lv}\ \isavar{ante}\ \isavar{X}{\isacharsemicolon}{\kern0pt}\ {\isasymAnd}\isabound{j}{\isachardot}{\kern0pt}\ \isavar{Kp}\ \isabound{j}\ {\isasymLongrightarrow}\ \isavar{Kp{\isacharprime}{\kern0pt}}\ \isabound{j}{\isacharsemicolon}{\kern0pt}\ {\isasymAnd}\isabound{l}\ \isabound{{\isasymphi}}{\isachardot}{\kern0pt}\ \isavar{L{\isacharprime}{\kern0pt}}\ \isabound{l}\ \isabound{{\isasymphi}}\ {\isasymLongrightarrow}\ \isavar{L}\ \isabound{l}\ \isabound{{\isasymphi}}{\isacharsemicolon}{\kern0pt}\ \isaconst{sri{\isacharunderscore}{\kern0pt}host{\isachardot}{\kern0pt}rkh}\ \isavar{E}\ \isavar{ar}\ \isavar{lv}\ \isavar{ante}\ \isavar{X}\ \isavar{bnd}\ \isavar{L}\ \isavar{Kp}\ \isavar{s}\ \isavar{t}\ \isavar{w}{\isasymrbrakk}\ {\isasymLongrightarrow}\ \isaconst{sri{\isacharunderscore}{\kern0pt}host{\isachardot}{\kern0pt}rkh}\ \isavar{E}\ \isavar{ar}\ \isavar{lv}\ \isavar{ante}\ \isavar{X}\ \isavar{bnd}\ \isavar{L{\isacharprime}{\kern0pt}}\ \isavar{Kp{\isacharprime}{\kern0pt}}\ \isavar{s}\ \isavar{t}\ \isavar{w}\isasep\isanewline%
}%
\SNIP{Hybrids-Paper-Statements:thm:sri-anti+1-2}{%
{\isasymlbrakk}\isaconst{sri{\isacharunderscore}{\kern0pt}host}\ \isavar{slt}\ \isavar{sR}\ \isavar{E}\ \isavar{ar}\ \isavar{lv}\ \isavar{ante}\ \isavar{X}{\isacharsemicolon}{\kern0pt}\ {\isasymAnd}\isabound{j}{\isachardot}{\kern0pt}\ \isavar{Kp}\ \isabound{j}\ {\isasymLongrightarrow}\ \isavar{Kp{\isacharprime}{\kern0pt}}\ \isabound{j}{\isacharsemicolon}{\kern0pt}\ {\isasymAnd}\isabound{l}\ \isabound{{\isasymphi}}{\isachardot}{\kern0pt}\ \isavar{L{\isacharprime}{\kern0pt}}\ \isabound{l}\ \isabound{{\isasymphi}}\ {\isasymLongrightarrow}\ \isavar{L}\ \isabound{l}\ \isabound{{\isasymphi}}{\isacharsemicolon}{\kern0pt}\ \isaconst{sri{\isacharunderscore}{\kern0pt}host{\isachardot}{\kern0pt}rko}\ \isavar{E}\ \isavar{ar}\ \isavar{lv}\ \isavar{ante}\ \isavar{X}\ \isavar{bnd}\ \isavar{L}\ \isavar{Kp}\ \isavar{s}\ \isavar{t}\ \isavar{r}{\isasymrbrakk}\ {\isasymLongrightarrow}\ \isaconst{sri{\isacharunderscore}{\kern0pt}host{\isachardot}{\kern0pt}rko}\ \isavar{E}\ \isavar{ar}\ \isavar{lv}\ \isavar{ante}\ \isavar{X}\ \isavar{bnd}\ \isavar{L{\isacharprime}{\kern0pt}}\ \isavar{Kp{\isacharprime}{\kern0pt}}\ \isavar{s}\ \isavar{t}\ \isavar{r}}%
}%
\SNIP{Hybrids-Paper-Statements:thm:sri-anti-inst+1-0}{%
\isakeywordONE{thm}\isamarkupfalse%
\ sri{\isacharunderscore}{\kern0pt}anti{\isacharunderscore}{\kern0pt}inst%
\isanewline%
}%
\SNIP{Hybrids-Paper-Statements:thm:sri-anti-inst+1-1}{%
\isa{{\isasymlbrakk}\isaconst{sri{\isacharunderscore}{\kern0pt}host}\ \isavar{slt}\ \isavar{sR}\ \isavar{E}\ \isavar{ar}\ \isavar{lv}\ \isavar{ante}\ \isavar{X}{\isacharsemicolon}{\kern0pt}\ {\isasymAnd}\isabound{j}{\isachardot}{\kern0pt}\ \isavar{Kp}\ \isabound{j}\ {\isasymLongrightarrow}\ \isavar{Kp{\isacharprime}{\kern0pt}}\ \isabound{j}{\isacharsemicolon}{\kern0pt}\ {\isasymAnd}\isabound{k}\ \isabound{ns}{\isachardot}{\kern0pt}\ {\isasymlbrakk}\isabound{k}\ {\isasymin}\ \isavar{E}{\isacharsemicolon}{\kern0pt}\ \isaconst{length}\ \isabound{ns}\ {\isacharequal}{\kern0pt}\ \isavar{ar}\ \isabound{k}{\isacharsemicolon}{\kern0pt}\ \isavar{L{\isacharprime}{\kern0pt}}\ {\isacharparenleft}{\kern0pt}\isavar{lv}\ \isabound{k}{\isacharparenright}{\kern0pt}\ {\isacharparenleft}{\kern0pt}\isavar{ante}\ \isabound{k}\ {\isacharparenleft}{\kern0pt}\isaconst{map}\ \isaconst{trm{\isacharunderscore}{\kern0pt}num}\ \isabound{ns}{\isacharparenright}{\kern0pt}{\isacharparenright}{\kern0pt}{\isasymrbrakk}\ {\isasymLongrightarrow}\ \isavar{L}\ {\isacharparenleft}{\kern0pt}\isavar{lv}\ \isabound{k}{\isacharparenright}{\kern0pt}\ {\isacharparenleft}{\kern0pt}\isavar{ante}\ \isabound{k}\ {\isacharparenleft}{\kern0pt}\isaconst{map}\ \isaconst{trm{\isacharunderscore}{\kern0pt}num}\ \isabound{ns}{\isacharparenright}{\kern0pt}{\isacharparenright}{\kern0pt}{\isacharsemicolon}{\kern0pt}\ \isaconst{sri{\isacharunderscore}{\kern0pt}host{\isachardot}{\kern0pt}rkh}\ \isavar{E}\ \isavar{ar}\ \isavar{lv}\ \isavar{ante}\ \isavar{X}\ \isavar{bnd}\ \isavar{L}\ \isavar{Kp}\ \isavar{s}\ \isavar{t}\ \isavar{w}{\isasymrbrakk}\ {\isasymLongrightarrow}\ \isaconst{sri{\isacharunderscore}{\kern0pt}host{\isachardot}{\kern0pt}rkh}\ \isavar{E}\ \isavar{ar}\ \isavar{lv}\ \isavar{ante}\ \isavar{X}\ \isavar{bnd}\ \isavar{L{\isacharprime}{\kern0pt}}\ \isavar{Kp{\isacharprime}{\kern0pt}}\ \isavar{s}\ \isavar{t}\ \isavar{w}\isasep\isanewline%
}%
\SNIP{Hybrids-Paper-Statements:thm:sri-anti-inst+1-2}{%
{\isasymlbrakk}\isaconst{sri{\isacharunderscore}{\kern0pt}host}\ \isavar{slt}\ \isavar{sR}\ \isavar{E}\ \isavar{ar}\ \isavar{lv}\ \isavar{ante}\ \isavar{X}{\isacharsemicolon}{\kern0pt}\ {\isasymAnd}\isabound{j}{\isachardot}{\kern0pt}\ \isavar{Kp}\ \isabound{j}\ {\isasymLongrightarrow}\ \isavar{Kp{\isacharprime}{\kern0pt}}\ \isabound{j}{\isacharsemicolon}{\kern0pt}\ {\isasymAnd}\isabound{k}\ \isabound{ns}{\isachardot}{\kern0pt}\ {\isasymlbrakk}\isabound{k}\ {\isasymin}\ \isavar{E}{\isacharsemicolon}{\kern0pt}\ \isaconst{length}\ \isabound{ns}\ {\isacharequal}{\kern0pt}\ \isavar{ar}\ \isabound{k}{\isacharsemicolon}{\kern0pt}\ \isavar{L{\isacharprime}{\kern0pt}}\ {\isacharparenleft}{\kern0pt}\isavar{lv}\ \isabound{k}{\isacharparenright}{\kern0pt}\ {\isacharparenleft}{\kern0pt}\isavar{ante}\ \isabound{k}\ {\isacharparenleft}{\kern0pt}\isaconst{map}\ \isaconst{trm{\isacharunderscore}{\kern0pt}num}\ \isabound{ns}{\isacharparenright}{\kern0pt}{\isacharparenright}{\kern0pt}{\isasymrbrakk}\ {\isasymLongrightarrow}\ \isavar{L}\ {\isacharparenleft}{\kern0pt}\isavar{lv}\ \isabound{k}{\isacharparenright}{\kern0pt}\ {\isacharparenleft}{\kern0pt}\isavar{ante}\ \isabound{k}\ {\isacharparenleft}{\kern0pt}\isaconst{map}\ \isaconst{trm{\isacharunderscore}{\kern0pt}num}\ \isabound{ns}{\isacharparenright}{\kern0pt}{\isacharparenright}{\kern0pt}{\isacharsemicolon}{\kern0pt}\ \isaconst{sri{\isacharunderscore}{\kern0pt}host{\isachardot}{\kern0pt}rko}\ \isavar{E}\ \isavar{ar}\ \isavar{lv}\ \isavar{ante}\ \isavar{X}\ \isavar{bnd}\ \isavar{L}\ \isavar{Kp}\ \isavar{s}\ \isavar{t}\ \isavar{r}{\isasymrbrakk}\ {\isasymLongrightarrow}\ \isaconst{sri{\isacharunderscore}{\kern0pt}host{\isachardot}{\kern0pt}rko}\ \isavar{E}\ \isavar{ar}\ \isavar{lv}\ \isavar{ante}\ \isavar{X}\ \isavar{bnd}\ \isavar{L{\isacharprime}{\kern0pt}}\ \isavar{Kp{\isacharprime}{\kern0pt}}\ \isavar{s}\ \isavar{t}\ \isavar{r}}%
}%
\SNIP{Hybrids-Paper-Statements:thm:sri-base-agree+1-0}{%
\isakeywordONE{thm}\isamarkupfalse%
\ sri{\isacharunderscore}{\kern0pt}base{\isacharunderscore}{\kern0pt}agree%
\isanewline%
}%
\SNIP{Hybrids-Paper-Statements:thm:sri-base-agree+1-1}{%
\isa{{\isasymlbrakk}\isaconst{sri{\isacharunderscore}{\kern0pt}host}\ \isavar{slt}\ \isavar{sR}\ \isavar{E}\ \isavar{ar}\ \isavar{lv}\ \isavar{ante}\ \isavar{X}{\isacharsemicolon}{\kern0pt}\ \isaconst{wft}\ \isavar{t}{\isasymrbrakk}\ {\isasymLongrightarrow}\ {\isacharparenleft}{\kern0pt}{\isasymexists}\isabound{s}{\isachardot}{\kern0pt}\ \isaconst{sri{\isacharunderscore}{\kern0pt}host{\isachardot}{\kern0pt}rko}\ \isavar{E}\ \isavar{ar}\ \isavar{lv}\ \isavar{ante}\ \isavar{X}\ \isavar{bnd}\ \isavar{L}\ \isavar{Kp}\ \isabound{s}\ \isavar{t}\ \isavar{r}{\isacharparenright}{\kern0pt}\ {\isacharequal}{\kern0pt}\ {\isacharparenleft}{\kern0pt}{\isasymexists}\isabound{s}{\isachardot}{\kern0pt}\ \isaconst{gsem{\isachardot}{\kern0pt}gwosr}\ {\isacharparenleft}{\kern0pt}\isaconst{sri{\isacharunderscore}{\kern0pt}host{\isachardot}{\kern0pt}sri{\isacharunderscore}{\kern0pt}bS}\ \isavar{E}\ \isavar{ar}\ \isavar{ante}\ \isavar{X}\ \isavar{bnd}{\isacharparenright}{\kern0pt}\ \isabound{s}\ \isavar{t}\ \isavar{r}{\isacharparenright}{\kern0pt}}%
}%
\SNIP{Hybrids-Paper-Statements:thm:sri-cbody-bsub+1-0}{%
\isakeywordONE{thm}\isamarkupfalse%
\ sri{\isacharunderscore}{\kern0pt}cbody{\isacharunderscore}{\kern0pt}bsub%
\isanewline%
}%
\SNIP{Hybrids-Paper-Statements:thm:sri-cbody-bsub+1-1}{%
\isa{\isaconst{sri{\isacharunderscore}{\kern0pt}host}\ \isavar{slt}\ \isavar{sR}\ \isavar{E}\ \isavar{ar}\ \isavar{lv}\ \isavar{ante}\ \isavar{X}\ {\isasymLongrightarrow}\ \isaconst{bsub}\ \isavar{Y}\ {\isacharparenleft}{\kern0pt}\isaconst{sri{\isacharunderscore}{\kern0pt}F}\ \isavar{k}\ {\isacharbrackleft}{\kern0pt}\isactrlbold v\isactrlsub {\isadigit{0}}{\isacharbrackright}{\kern0pt}\ {\isacharparenleft}{\kern0pt}{\isasymupharpoonleft}{\isacharparenleft}{\kern0pt}\isactrlbold {\isadigit{0}}\ \isactrlbold {\isacharequal}{\kern0pt}\ \isactrlbold n{\isadigit{1}}{\isacharparenright}{\kern0pt}{\isacharparenright}{\kern0pt}{\isacharparenright}{\kern0pt}\ {\isacharequal}{\kern0pt}\ \isaconst{sri{\isacharunderscore}{\kern0pt}F}\ \isavar{k}\ {\isacharbrackleft}{\kern0pt}\isavar{Y}{\isacharbrackright}{\kern0pt}\ {\isacharparenleft}{\kern0pt}\isactrlbold {\isadigit{0}}\ \isactrlbold {\isacharequal}{\kern0pt}\ \isactrlbold n{\isadigit{1}}{\isacharparenright}{\kern0pt}}%
}%
\SNIP{Hybrids-Paper-Statements:thm:sri-cert-allT+1-0}{%
\isakeywordONE{thm}\isamarkupfalse%
\ sri{\isacharunderscore}{\kern0pt}cert{\isacharunderscore}{\kern0pt}allT%
\isanewline%
}%
\SNIP{Hybrids-Paper-Statements:thm:sri-cert-allT+1-1}{%
\isa{{\isasymlbrakk}\isaconst{sri{\isacharunderscore}{\kern0pt}host}\ \isavar{slt}\ \isavar{sR}\ \isavar{E}\ \isavar{ar}\ \isavar{lv}\ \isavar{ante}\ \isavar{X}{\isacharsemicolon}{\kern0pt}\ \isaconst{prf{\isacharunderscore}{\kern0pt}derives{\isachardot}{\kern0pt}entails}\ {\isacharparenleft}{\kern0pt}\isaconst{sri{\isacharunderscore}{\kern0pt}host{\isachardot}{\kern0pt}sri{\isacharunderscore}{\kern0pt}derives}\ \isavar{E}\ \isavar{ar}\ \isavar{ante}\ \isavar{X}\ \isavar{bnd}{\isacharparenright}{\kern0pt}\ {\isasymemptyset}\ {\isacharparenleft}{\kern0pt}\isactrlbold A\ \isactrlbold {\isasymcdot}\ \isavar{w}{\isacharparenright}{\kern0pt}{\isasymrbrakk}\ {\isasymLongrightarrow}\ \isaconst{prf{\isacharunderscore}{\kern0pt}derives{\isachardot}{\kern0pt}entails}\ {\isacharparenleft}{\kern0pt}\isaconst{sri{\isacharunderscore}{\kern0pt}host{\isachardot}{\kern0pt}sri{\isacharunderscore}{\kern0pt}derives}\ \isavar{E}\ \isavar{ar}\ \isavar{ante}\ \isavar{X}\ \isavar{bnd}{\isacharparenright}{\kern0pt}\ {\isacharbraceleft}{\kern0pt}{\isacharbar}{\kern0pt}\isactrlbold v\isactrlsub {\isadigit{0}}\ \isactrlbold N{\isacharbar}{\kern0pt}{\isacharbraceright}{\kern0pt}\ {\isacharparenleft}{\kern0pt}{\isacharparenleft}{\kern0pt}{\isasymupharpoonleft}\isavar{w}{\isacharparenright}{\kern0pt}\ \isactrlbold {\isasymcdot}\ \isactrlbold v\isactrlsub {\isadigit{0}}{\isacharparenright}{\kern0pt}}%
}%
\SNIP{Hybrids-Paper-Statements:thm:sri-cert-rga+1-0}{%
\isakeywordONE{thm}\isamarkupfalse%
\ sri{\isacharunderscore}{\kern0pt}cert{\isacharunderscore}{\kern0pt}rga%
\isanewline%
}%
\SNIP{Hybrids-Paper-Statements:thm:sri-cert-rga+1-1}{%
\isa{{\isasymlbrakk}\isaconst{sri{\isacharunderscore}{\kern0pt}host}\ \isavar{slt}\ \isavar{sR}\ \isavar{E}\ \isavar{ar}\ \isavar{lv}\ \isavar{ante}\ \isavar{X}{\isacharsemicolon}{\kern0pt}\ \isaconst{entails}\ {\isasymemptyset}\ \isavar{c}{\isasymrbrakk}\ {\isasymLongrightarrow}\ \isaconst{prf{\isacharunderscore}{\kern0pt}derives{\isachardot}{\kern0pt}entails}\ {\isacharparenleft}{\kern0pt}\isaconst{sri{\isacharunderscore}{\kern0pt}host{\isachardot}{\kern0pt}sri{\isacharunderscore}{\kern0pt}derives}\ \isavar{E}\ \isavar{ar}\ \isavar{ante}\ \isavar{X}\ \isavar{bnd}{\isacharparenright}{\kern0pt}\ {\isasymemptyset}\ \isavar{c}}%
}%
\SNIP{Hybrids-Paper-Statements:thm:sri-cfix-elim+1-0}{%
\isakeywordONE{thm}\isamarkupfalse%
\ sri{\isacharunderscore}{\kern0pt}cfix{\isacharunderscore}{\kern0pt}elim%
\isanewline%
}%
\SNIP{Hybrids-Paper-Statements:thm:sri-cfix-elim+1-1}{%
\isa{{\isasymlbrakk}\isaconst{sri{\isacharunderscore}{\kern0pt}host}\ \isavar{slt}\ \isavar{sR}\ \isavar{E}\ \isavar{ar}\ \isavar{lv}\ \isavar{ante}\ \isavar{X}{\isacharsemicolon}{\kern0pt}\ \isavar{k}\ {\isasymin}\ \isavar{E}{\isacharsemicolon}{\kern0pt}\ \isavar{ar}\ \isavar{k}\ {\isacharequal}{\kern0pt}\ {\isadigit{1}}{\isacharsemicolon}{\kern0pt}\ {\isasymAnd}\isabound{t}{\isachardot}{\kern0pt}\ \isavar{ante}\ \isavar{k}\ {\isacharbrackleft}{\kern0pt}\isabound{t}{\isacharbrackright}{\kern0pt}\ {\isacharequal}{\kern0pt}\ \isabound{t}{\isasymrbrakk}\ {\isasymLongrightarrow}\ \isaconst{prf{\isacharunderscore}{\kern0pt}derives{\isachardot}{\kern0pt}entails}\ {\isacharparenleft}{\kern0pt}\isaconst{sri{\isacharunderscore}{\kern0pt}host{\isachardot}{\kern0pt}sri{\isacharunderscore}{\kern0pt}derives}\ \isavar{E}\ \isavar{ar}\ \isavar{ante}\ \isavar{X}\ \isavar{bnd}{\isacharparenright}{\kern0pt}\ {\isacharbraceleft}{\kern0pt}{\isacharbar}{\kern0pt}\isaconst{sri{\isacharunderscore}{\kern0pt}cfix}\ \isavar{k}{\isacharbar}{\kern0pt}{\isacharbraceright}{\kern0pt}\ {\isacharparenleft}{\kern0pt}\isactrlbold {\isadigit{0}}\ \isactrlbold {\isacharequal}{\kern0pt}\ \isactrlbold n{\isadigit{1}}{\isacharparenright}{\kern0pt}}%
}%
\SNIP{Hybrids-Paper-Statements:thm:sri-common-bound+1-0}{%
\isakeywordONE{thm}\isamarkupfalse%
\ sri{\isacharunderscore}{\kern0pt}common{\isacharunderscore}{\kern0pt}bound%
\isanewline%
}%
\SNIP{Hybrids-Paper-Statements:thm:sri-common-bound+1-1}{%
\isa{{\isasymlbrakk}\isaconst{sri{\isacharunderscore}{\kern0pt}host}\ \isavar{slt}\ \isavar{sR}\ \isavar{E}\ \isavar{ar}\ \isavar{lv}\ \isavar{ante}\ \isavar{X}{\isacharsemicolon}{\kern0pt}\ {\isasymforall}\isabound{i}{\isacharless}{\kern0pt}\isavar{n}{\isachardot}{\kern0pt}\ {\isasymexists}\isabound{s{\isacharprime}{\kern0pt}}{\isachardot}{\kern0pt}\ \isaconst{sri{\isacharunderscore}{\kern0pt}host{\isachardot}{\kern0pt}rko}\ \isavar{E}\ \isavar{ar}\ \isavar{lv}\ \isavar{ante}\ \isavar{X}\ \isavar{bnd}\ \isavar{L}\ \isavar{Kp}\ \isabound{s{\isacharprime}{\kern0pt}}\ {\isacharparenleft}{\kern0pt}\isavar{us}\ {\isacharbang}{\kern0pt}\ \isabound{i}{\isacharparenright}{\kern0pt}\ {\isacharparenleft}{\kern0pt}\isavar{ns}\ {\isacharbang}{\kern0pt}\ \isabound{i}{\isacharparenright}{\kern0pt}{\isasymrbrakk}\ {\isasymLongrightarrow}\ {\isasymexists}\isabound{s}{\isachardot}{\kern0pt}\ {\isasymforall}\isabound{i}{\isacharless}{\kern0pt}\isavar{n}{\isachardot}{\kern0pt}\ \isaconst{sri{\isacharunderscore}{\kern0pt}host{\isachardot}{\kern0pt}rko}\ \isavar{E}\ \isavar{ar}\ \isavar{lv}\ \isavar{ante}\ \isavar{X}\ \isavar{bnd}\ \isavar{L}\ \isavar{Kp}\ \isabound{s}\ {\isacharparenleft}{\kern0pt}\isavar{us}\ {\isacharbang}{\kern0pt}\ \isabound{i}{\isacharparenright}{\kern0pt}\ {\isacharparenleft}{\kern0pt}\isavar{ns}\ {\isacharbang}{\kern0pt}\ \isabound{i}{\isacharparenright}{\kern0pt}}%
}%
\SNIP{Hybrids-Paper-Statements:thm:sri-common-step+1-0}{%
\isakeywordONE{thm}\isamarkupfalse%
\ sri{\isacharunderscore}{\kern0pt}common{\isacharunderscore}{\kern0pt}step%
\isanewline%
}%
\SNIP{Hybrids-Paper-Statements:thm:sri-common-step+1-1}{%
\isa{{\isasymlbrakk}\isaconst{sri{\isacharunderscore}{\kern0pt}host}\ \isavar{slt}\ \isavar{sR}\ \isavar{E}\ \isavar{ar}\ \isavar{lv}\ \isavar{ante}\ \isavar{X}{\isacharsemicolon}{\kern0pt}\ {\isasymforall}\isabound{i}{\isacharless}{\kern0pt}\isavar{m}{\isachardot}{\kern0pt}\ {\isasymexists}\isabound{s}{\isachardot}{\kern0pt}\ \isaconst{sri{\isacharunderscore}{\kern0pt}host{\isachardot}{\kern0pt}rko}\ \isavar{E}\ \isavar{ar}\ \isavar{lv}\ \isavar{ante}\ \isavar{X}\ \isavar{bnd}\ \isavar{L}\ \isavar{Kp}\ \isabound{s}\ {\isacharparenleft}{\kern0pt}\isavar{ts}\ {\isacharbang}{\kern0pt}\ \isabound{i}{\isacharparenright}{\kern0pt}\ {\isacharparenleft}{\kern0pt}\isavar{ns}\ {\isacharbang}{\kern0pt}\ \isabound{i}{\isacharparenright}{\kern0pt}{\isasymrbrakk}\ {\isasymLongrightarrow}\ {\isasymexists}\isabound{s}{\isachardot}{\kern0pt}\ {\isasymforall}\isabound{i}{\isacharless}{\kern0pt}\isavar{m}{\isachardot}{\kern0pt}\ \isaconst{sri{\isacharunderscore}{\kern0pt}host{\isachardot}{\kern0pt}rko}\ \isavar{E}\ \isavar{ar}\ \isavar{lv}\ \isavar{ante}\ \isavar{X}\ \isavar{bnd}\ \isavar{L}\ \isavar{Kp}\ \isabound{s}\ {\isacharparenleft}{\kern0pt}\isavar{ts}\ {\isacharbang}{\kern0pt}\ \isabound{i}{\isacharparenright}{\kern0pt}\ {\isacharparenleft}{\kern0pt}\isavar{ns}\ {\isacharbang}{\kern0pt}\ \isabound{i}{\isacharparenright}{\kern0pt}}%
}%
\SNIP{Hybrids-Paper-Statements:thm:sri-down-gen+1-0}{%
\isakeywordONE{thm}\isamarkupfalse%
\ sri{\isacharunderscore}{\kern0pt}down{\isacharunderscore}{\kern0pt}gen%
\isanewline%
}%
\SNIP{Hybrids-Paper-Statements:thm:sri-down-gen+1-1}{%
\isa{{\isasymlbrakk}\isaconst{sri{\isacharunderscore}{\kern0pt}host}\ \isavar{slt}\ \isavar{sR}\ \isavar{E}\ \isavar{ar}\ \isavar{lv}\ \isavar{ante}\ \isavar{X}{\isacharsemicolon}{\kern0pt}\ \isaconst{sri{\isacharunderscore}{\kern0pt}host{\isachardot}{\kern0pt}rkh}\ \isavar{E}\ \isavar{ar}\ \isavar{lv}\ \isavar{ante}\ \isavar{X}\ \isavar{bnd}\ \isavar{L}\ {\isacharparenleft}{\kern0pt}{\isasymlambda}{\isacharunderscore}{\kern0pt}{\isachardot}{\kern0pt}\ \isaconst{True}{\isacharparenright}{\kern0pt}\ \isavar{s}\ \isavar{t}\ \isavar{w}{\isasymrbrakk}\ {\isasymLongrightarrow}\ \isaconst{sri{\isacharunderscore}{\kern0pt}ok}\ \isavar{E}\ \isavar{P}\ \isavar{t}\ {\isasymlongrightarrow}\ \isaconst{sri{\isacharunderscore}{\kern0pt}host{\isachardot}{\kern0pt}rkh}\ \isavar{E}\ \isavar{ar}\ \isavar{lv}\ \isavar{ante}\ \isavar{X}\ \isavar{bnd}\ \isavar{L}\ \isavar{P}\ \isavar{s}\ \isavar{t}\ \isavar{w}\ {\isasymand}\ \isaconst{sri{\isacharunderscore}{\kern0pt}host{\isachardot}{\kern0pt}sri{\isacharunderscore}{\kern0pt}okh}\ \isavar{E}\ \isavar{P}\ \isavar{w}\isasep\isanewline%
}%
\SNIP{Hybrids-Paper-Statements:thm:sri-down-gen+1-2}{%
{\isasymlbrakk}\isaconst{sri{\isacharunderscore}{\kern0pt}host}\ \isavar{slt}\ \isavar{sR}\ \isavar{E}\ \isavar{ar}\ \isavar{lv}\ \isavar{ante}\ \isavar{X}{\isacharsemicolon}{\kern0pt}\ \isaconst{sri{\isacharunderscore}{\kern0pt}host{\isachardot}{\kern0pt}rko}\ \isavar{E}\ \isavar{ar}\ \isavar{lv}\ \isavar{ante}\ \isavar{X}\ \isavar{bnd}\ \isavar{L}\ {\isacharparenleft}{\kern0pt}{\isasymlambda}{\isacharunderscore}{\kern0pt}{\isachardot}{\kern0pt}\ \isaconst{True}{\isacharparenright}{\kern0pt}\ \isavar{s}\ \isavar{t}\ \isavar{r}{\isasymrbrakk}\ {\isasymLongrightarrow}\ \isaconst{sri{\isacharunderscore}{\kern0pt}ok}\ \isavar{E}\ \isavar{P}\ \isavar{t}\ {\isasymlongrightarrow}\ \isaconst{sri{\isacharunderscore}{\kern0pt}host{\isachardot}{\kern0pt}rko}\ \isavar{E}\ \isavar{ar}\ \isavar{lv}\ \isavar{ante}\ \isavar{X}\ \isavar{bnd}\ \isavar{L}\ \isavar{P}\ \isavar{s}\ \isavar{t}\ \isavar{r}}%
}%
\SNIP{Hybrids-Paper-Statements:thm:sri-dx-nind+1-0}{%
\isakeywordONE{thm}\isamarkupfalse%
\ sri{\isacharunderscore}{\kern0pt}dx{\isacharunderscore}{\kern0pt}nind%
\isanewline%
}%
\SNIP{Hybrids-Paper-Statements:thm:sri-dx-nind+1-1}{%
\isa{{\isasymlbrakk}\isaconst{sri{\isacharunderscore}{\kern0pt}host}\ \isavar{slt}\ \isavar{sR}\ \isavar{E}\ \isavar{ar}\ \isavar{lv}\ \isavar{ante}\ \isavar{X}{\isacharsemicolon}{\kern0pt}\ \isaconst{sri{\isacharunderscore}{\kern0pt}tab{\isachardot}{\kern0pt}sri{\isacharunderscore}{\kern0pt}nind}\ \isavar{E}\ \isavar{P}\ \isavar{{\isasymGamma}}\ \isavar{c}{\isasymrbrakk}\ {\isasymLongrightarrow}\ \isaconst{sri{\isacharunderscore}{\kern0pt}host{\isachardot}{\kern0pt}sri{\isacharunderscore}{\kern0pt}dx}\ \isavar{E}\ \isavar{P}\ \isavar{{\isasymGamma}}\ \isavar{c}}%
}%
\SNIP{Hybrids-Paper-Statements:thm:sri-dx-rga+1-0}{%
\isakeywordONE{thm}\isamarkupfalse%
\ sri{\isacharunderscore}{\kern0pt}dx{\isacharunderscore}{\kern0pt}rga%
\isanewline%
}%
\SNIP{Hybrids-Paper-Statements:thm:sri-dx-rga+1-1}{%
\isa{{\isasymlbrakk}\isaconst{sri{\isacharunderscore}{\kern0pt}host}\ \isavar{slt}\ \isavar{sR}\ \isavar{E}\ \isavar{ar}\ \isavar{lv}\ \isavar{ante}\ \isavar{X}{\isacharsemicolon}{\kern0pt}\ \isavar{P}\ {\isasymD}{\isasymlbrakk}\isavar{{\isasymGamma}}\ {\isasymturnstile}\ \isavar{c}{\isasymrbrakk}{\isasymrbrakk}\ {\isasymLongrightarrow}\ \isaconst{sri{\isacharunderscore}{\kern0pt}host{\isachardot}{\kern0pt}sri{\isacharunderscore}{\kern0pt}dx}\ \isavar{E}\ \isavar{P}\ \isavar{{\isasymGamma}}\ \isavar{c}}%
}%
\SNIP{Hybrids-Paper-Statements:thm:sri-dx-split+1-0}{%
\isakeywordONE{thm}\isamarkupfalse%
\ sri{\isacharunderscore}{\kern0pt}dx{\isacharunderscore}{\kern0pt}split%
\isanewline%
}%
\SNIP{Hybrids-Paper-Statements:thm:sri-dx-split+1-1}{%
\isa{{\isasymlbrakk}\isaconst{sri{\isacharunderscore}{\kern0pt}host}\ \isavar{slt}\ \isavar{sR}\ \isavar{E}\ \isavar{ar}\ \isavar{lv}\ \isavar{ante}\ \isavar{X}{\isacharsemicolon}{\kern0pt}\ \isaconst{sri{\isacharunderscore}{\kern0pt}host{\isachardot}{\kern0pt}sri{\isacharunderscore}{\kern0pt}derives}\ \isavar{E}\ \isavar{ar}\ \isavar{ante}\ \isavar{X}\ \isavar{bnd}\ \isavar{P}\ \isavar{{\isasymGamma}}\ \isavar{c}{\isasymrbrakk}\ {\isasymLongrightarrow}\ \isaconst{sri{\isacharunderscore}{\kern0pt}host{\isachardot}{\kern0pt}sri{\isacharunderscore}{\kern0pt}dx}\ \isavar{E}\ \isavar{P}\ \isavar{{\isasymGamma}}\ \isavar{c}\ {\isasymor}\ \isaconst{sri{\isacharunderscore}{\kern0pt}tab{\isachardot}{\kern0pt}sri{\isacharunderscore}{\kern0pt}IB}\ \isavar{E}\ \isavar{ar}\ \isavar{ante}\ \isavar{bnd}\ \isavar{P}\ \isavar{{\isasymGamma}}\ \isavar{c}\ {\isasymor}\ \isaconst{sri{\isacharunderscore}{\kern0pt}tab{\isachardot}{\kern0pt}sri{\isacharunderscore}{\kern0pt}E}\ \isavar{E}\ \isavar{ar}\ \isavar{ante}\ \isavar{P}\ \isavar{{\isasymGamma}}\ \isavar{c}\ {\isasymor}\ \isavar{X}\ \isavar{P}\ \isavar{{\isasymGamma}}\ \isavar{c}}%
}%
\SNIP{Hybrids-Paper-Statements:thm:sri-dx-wrows+1-0}{%
\isakeywordONE{thm}\isamarkupfalse%
\ sri{\isacharunderscore}{\kern0pt}dx{\isacharunderscore}{\kern0pt}wrows%
\isanewline%
}%
\SNIP{Hybrids-Paper-Statements:thm:sri-dx-wrows+1-1}{%
\isa{{\isasymlbrakk}\isaconst{sri{\isacharunderscore}{\kern0pt}host}\ \isavar{slt}\ \isavar{sR}\ \isavar{E}\ \isavar{ar}\ \isavar{lv}\ \isavar{ante}\ \isavar{X}{\isacharsemicolon}{\kern0pt}\ \isaconst{sri{\isacharunderscore}{\kern0pt}tab{\isachardot}{\kern0pt}sri{\isacharunderscore}{\kern0pt}wrows}\ \isavar{E}\ \isavar{P}\ \isavar{{\isasymGamma}}\ \isavar{c}{\isasymrbrakk}\ {\isasymLongrightarrow}\ \isaconst{sri{\isacharunderscore}{\kern0pt}host{\isachardot}{\kern0pt}sri{\isacharunderscore}{\kern0pt}dx}\ \isavar{E}\ \isavar{P}\ \isavar{{\isasymGamma}}\ \isavar{c}}%
}%
\SNIP{Hybrids-Paper-Statements:thm:sri-embed+1-0}{%
\isakeywordONE{thm}\isamarkupfalse%
\ sri{\isacharunderscore}{\kern0pt}embed%
\isanewline%
}%
\SNIP{Hybrids-Paper-Statements:thm:sri-embed+1-1}{%
\isa{{\isasymlbrakk}\isaconst{sri{\isacharunderscore}{\kern0pt}host}\ \isavar{slt}\ \isavar{sR}\ \isavar{E}\ \isavar{ar}\ \isavar{lv}\ \isavar{ante}\ \isavar{X}{\isacharsemicolon}{\kern0pt}\ \isaconst{entails}\ \isavar{H}\ \isavar{c}{\isasymrbrakk}\ {\isasymLongrightarrow}\ \isaconst{prf{\isacharunderscore}{\kern0pt}derives{\isachardot}{\kern0pt}entails}\ {\isacharparenleft}{\kern0pt}\isaconst{sri{\isacharunderscore}{\kern0pt}host{\isachardot}{\kern0pt}sri{\isacharunderscore}{\kern0pt}derives}\ \isavar{E}\ \isavar{ar}\ \isavar{ante}\ \isavar{X}\ \isavar{bnd}{\isacharparenright}{\kern0pt}\ \isavar{H}\ \isavar{c}}%
}%
\SNIP{Hybrids-Paper-Statements:thm:sri-empty-E+1-0}{%
\isakeywordONE{thm}\isamarkupfalse%
\ sri{\isacharunderscore}{\kern0pt}empty{\isacharunderscore}{\kern0pt}E%
\isanewline%
}%
\SNIP{Hybrids-Paper-Statements:thm:sri-empty-E+1-1}{%
\isa{{\isasymlbrakk}\isaconst{sri{\isacharunderscore}{\kern0pt}host}\ \isavar{slt}\ \isavar{sR}\ \isavar{E}\ \isavar{ar}\ \isavar{lv}\ \isavar{ante}\ \isavar{X}{\isacharsemicolon}{\kern0pt}\ \isavar{E}\ {\isacharequal}{\kern0pt}\ {\isacharbraceleft}{\kern0pt}{\isacharbraceright}{\kern0pt}{\isasymrbrakk}\ {\isasymLongrightarrow}\ {\isasymnot}\ \isaconst{sri{\isacharunderscore}{\kern0pt}tab{\isachardot}{\kern0pt}sri{\isacharunderscore}{\kern0pt}E}\ \isavar{E}\ \isavar{ar}\ \isavar{ante}\ \isavar{P}\ \isavar{{\isasymGamma}}\ \isavar{c}}%
}%
\SNIP{Hybrids-Paper-Statements:thm:sri-empty-I+1-0}{%
\isakeywordONE{thm}\isamarkupfalse%
\ sri{\isacharunderscore}{\kern0pt}empty{\isacharunderscore}{\kern0pt}I%
\isanewline%
}%
\SNIP{Hybrids-Paper-Statements:thm:sri-empty-I+1-1}{%
\isa{{\isasymlbrakk}\isaconst{sri{\isacharunderscore}{\kern0pt}host}\ \isavar{slt}\ \isavar{sR}\ \isavar{E}\ \isavar{ar}\ \isavar{lv}\ \isavar{ante}\ \isavar{X}{\isacharsemicolon}{\kern0pt}\ \isavar{E}\ {\isacharequal}{\kern0pt}\ {\isacharbraceleft}{\kern0pt}{\isacharbraceright}{\kern0pt}{\isasymrbrakk}\ {\isasymLongrightarrow}\ {\isasymnot}\ \isaconst{sri{\isacharunderscore}{\kern0pt}tab{\isachardot}{\kern0pt}sri{\isacharunderscore}{\kern0pt}IB}\ \isavar{E}\ \isavar{ar}\ \isavar{ante}\ \isavar{bnd}\ \isavar{P}\ \isavar{{\isasymGamma}}\ \isavar{c}}%
}%
\SNIP{Hybrids-Paper-Statements:thm:sri-empty-ev1+1-0}{%
\isakeywordONE{thm}\isamarkupfalse%
\ sri{\isacharunderscore}{\kern0pt}empty{\isacharunderscore}{\kern0pt}ev{\isadigit{1}}%
\isanewline%
}%
\SNIP{Hybrids-Paper-Statements:thm:sri-empty-ev1+1-1}{%
\isa{{\isasymlbrakk}\isaconst{sri{\isacharunderscore}{\kern0pt}host}\ \isavar{slt}\ \isavar{sR}\ \isavar{E}\ \isavar{ar}\ \isavar{lv}\ \isavar{ante}\ \isavar{X}{\isacharsemicolon}{\kern0pt}\ \isavar{E}\ {\isacharequal}{\kern0pt}\ {\isacharbraceleft}{\kern0pt}{\isacharbraceright}{\kern0pt}{\isacharsemicolon}{\kern0pt}\ \isaconst{sri{\isacharunderscore}{\kern0pt}host{\isachardot}{\kern0pt}sri{\isacharunderscore}{\kern0pt}derives}\ \isavar{E}\ \isavar{ar}\ \isavar{ante}\ \isavar{X}\ \isavar{bnd}\ {\isacharequal}{\kern0pt}\ \isaconst{derives}{\isacharsemicolon}{\kern0pt}\ \isaconst{sri{\isacharunderscore}{\kern0pt}host{\isachardot}{\kern0pt}rkh}\ \isavar{E}\ \isavar{ar}\ \isavar{lv}\ \isavar{ante}\ \isavar{X}\ \isavar{bnd}\ \isavar{L}\ \isavar{Kp}\ \isavar{s}\ \isavar{t}\ \isavar{w}{\isasymrbrakk}\ {\isasymLongrightarrow}\ {\isasymexists}\isabound{w{\isacharprime}{\kern0pt}}{\isachardot}{\kern0pt}\ \isavar{w}\ {\isacharequal}{\kern0pt}\ \isaconst{rkhR}\ \isabound{w{\isacharprime}{\kern0pt}}\ {\isasymand}\ \isaconst{gsem{\isachardot}{\kern0pt}gwhev}\ \isaconst{derives}\ \isavar{s}\ \isavar{t}\ \isabound{w{\isacharprime}{\kern0pt}}\isasep\isanewline%
}%
\SNIP{Hybrids-Paper-Statements:thm:sri-empty-ev1+1-2}{%
{\isasymlbrakk}\isaconst{sri{\isacharunderscore}{\kern0pt}host}\ \isavar{slt}\ \isavar{sR}\ \isavar{E}\ \isavar{ar}\ \isavar{lv}\ \isavar{ante}\ \isavar{X}{\isacharsemicolon}{\kern0pt}\ \isavar{E}\ {\isacharequal}{\kern0pt}\ {\isacharbraceleft}{\kern0pt}{\isacharbraceright}{\kern0pt}{\isacharsemicolon}{\kern0pt}\ \isaconst{sri{\isacharunderscore}{\kern0pt}host{\isachardot}{\kern0pt}sri{\isacharunderscore}{\kern0pt}derives}\ \isavar{E}\ \isavar{ar}\ \isavar{ante}\ \isavar{X}\ \isavar{bnd}\ {\isacharequal}{\kern0pt}\ \isaconst{derives}{\isacharsemicolon}{\kern0pt}\ \isaconst{sri{\isacharunderscore}{\kern0pt}host{\isachardot}{\kern0pt}rko}\ \isavar{E}\ \isavar{ar}\ \isavar{lv}\ \isavar{ante}\ \isavar{X}\ \isavar{bnd}\ \isavar{L}\ \isavar{Kp}\ \isavar{s}\ \isavar{t}\ \isavar{r}{\isasymrbrakk}\ {\isasymLongrightarrow}\ \isaconst{gsem{\isachardot}{\kern0pt}gwosr}\ \isaconst{derives}\ \isavar{s}\ \isavar{t}\ \isavar{r}}%
}%
\SNIP{Hybrids-Paper-Statements:thm:sri-empty-ev2+1-0}{%
\isakeywordONE{thm}\isamarkupfalse%
\ sri{\isacharunderscore}{\kern0pt}empty{\isacharunderscore}{\kern0pt}ev{\isadigit{2}}%
\isanewline%
}%
\SNIP{Hybrids-Paper-Statements:thm:sri-empty-ev2+1-1}{%
\isa{{\isasymlbrakk}\isaconst{sri{\isacharunderscore}{\kern0pt}host}\ \isavar{slt}\ \isavar{sR}\ \isavar{E}\ \isavar{ar}\ \isavar{lv}\ \isavar{ante}\ \isavar{X}{\isacharsemicolon}{\kern0pt}\ \isaconst{sri{\isacharunderscore}{\kern0pt}host{\isachardot}{\kern0pt}sri{\isacharunderscore}{\kern0pt}derives}\ \isavar{E}\ \isavar{ar}\ \isavar{ante}\ \isavar{X}\ \isavar{bnd}\ {\isacharequal}{\kern0pt}\ \isaconst{derives}{\isacharsemicolon}{\kern0pt}\ \isaconst{gsem{\isachardot}{\kern0pt}gwhev}\ \isaconst{derives}\ \isavar{s}\ \isavar{t}\ \isavar{w}{\isasymrbrakk}\ {\isasymLongrightarrow}\ \isaconst{sri{\isacharunderscore}{\kern0pt}host{\isachardot}{\kern0pt}rkh}\ \isavar{E}\ \isavar{ar}\ \isavar{lv}\ \isavar{ante}\ \isavar{X}\ \isavar{bnd}\ \isavar{L}\ \isavar{Kp}\ \isavar{s}\ \isavar{t}\ {\isacharparenleft}{\kern0pt}\isaconst{rkhR}\ \isavar{w}{\isacharparenright}{\kern0pt}\isasep\isanewline%
}%
\SNIP{Hybrids-Paper-Statements:thm:sri-empty-ev2+1-2}{%
{\isasymlbrakk}\isaconst{sri{\isacharunderscore}{\kern0pt}host}\ \isavar{slt}\ \isavar{sR}\ \isavar{E}\ \isavar{ar}\ \isavar{lv}\ \isavar{ante}\ \isavar{X}{\isacharsemicolon}{\kern0pt}\ \isaconst{sri{\isacharunderscore}{\kern0pt}host{\isachardot}{\kern0pt}sri{\isacharunderscore}{\kern0pt}derives}\ \isavar{E}\ \isavar{ar}\ \isavar{ante}\ \isavar{X}\ \isavar{bnd}\ {\isacharequal}{\kern0pt}\ \isaconst{derives}{\isacharsemicolon}{\kern0pt}\ \isaconst{gsem{\isachardot}{\kern0pt}gwosr}\ \isaconst{derives}\ \isavar{s}\ \isavar{t}\ \isavar{r}{\isasymrbrakk}\ {\isasymLongrightarrow}\ \isaconst{sri{\isacharunderscore}{\kern0pt}host{\isachardot}{\kern0pt}rko}\ \isavar{E}\ \isavar{ar}\ \isavar{lv}\ \isavar{ante}\ \isavar{X}\ \isavar{bnd}\ \isavar{L}\ \isavar{Kp}\ \isavar{s}\ \isavar{t}\ \isavar{r}}%
}%
\SNIP{Hybrids-Paper-Statements:thm:sri-empty-nind+1-0}{%
\isakeywordONE{thm}\isamarkupfalse%
\ sri{\isacharunderscore}{\kern0pt}empty{\isacharunderscore}{\kern0pt}nind%
\isanewline%
}%
\SNIP{Hybrids-Paper-Statements:thm:sri-empty-nind+1-1}{%
\isa{{\isasymlbrakk}\isaconst{sri{\isacharunderscore}{\kern0pt}host}\ \isavar{slt}\ \isavar{sR}\ \isavar{E}\ \isavar{ar}\ \isavar{lv}\ \isavar{ante}\ \isavar{X}{\isacharsemicolon}{\kern0pt}\ \isavar{E}\ {\isacharequal}{\kern0pt}\ {\isacharbraceleft}{\kern0pt}{\isacharbraceright}{\kern0pt}{\isacharsemicolon}{\kern0pt}\ \isaconst{sri{\isacharunderscore}{\kern0pt}tab{\isachardot}{\kern0pt}sri{\isacharunderscore}{\kern0pt}nind}\ \isavar{E}\ \isavar{P}\ \isavar{{\isasymGamma}}\ \isavar{c}{\isasymrbrakk}\ {\isasymLongrightarrow}\ \isavar{P}\ {\isasymD}{\isasymlbrakk}\isavar{{\isasymGamma}}\ {\isasymturnstile}\ \isavar{c}{\isasymrbrakk}}%
}%
\SNIP{Hybrids-Paper-Statements:thm:sri-empty-wrows+1-0}{%
\isakeywordONE{thm}\isamarkupfalse%
\ sri{\isacharunderscore}{\kern0pt}empty{\isacharunderscore}{\kern0pt}wrows%
\isanewline%
}%
\SNIP{Hybrids-Paper-Statements:thm:sri-empty-wrows+1-1}{%
\isa{{\isasymlbrakk}\isaconst{sri{\isacharunderscore}{\kern0pt}host}\ \isavar{slt}\ \isavar{sR}\ \isavar{E}\ \isavar{ar}\ \isavar{lv}\ \isavar{ante}\ \isavar{X}{\isacharsemicolon}{\kern0pt}\ \isavar{E}\ {\isacharequal}{\kern0pt}\ {\isacharbraceleft}{\kern0pt}{\isacharbraceright}{\kern0pt}{\isacharsemicolon}{\kern0pt}\ \isaconst{sri{\isacharunderscore}{\kern0pt}tab{\isachardot}{\kern0pt}sri{\isacharunderscore}{\kern0pt}wrows}\ \isavar{E}\ \isavar{P}\ \isavar{{\isasymGamma}}\ \isavar{c}{\isasymrbrakk}\ {\isasymLongrightarrow}\ \isavar{P}\ {\isasymD}{\isasymlbrakk}\isavar{{\isasymGamma}}\ {\isasymturnstile}\ \isavar{c}{\isasymrbrakk}}%
}%
\SNIP{Hybrids-Paper-Statements:thm:sri-ent1+1-0}{%
\isakeywordONE{thm}\isamarkupfalse%
\ sri{\isacharunderscore}{\kern0pt}ent{\isadigit{1}}%
\isanewline%
}%
\SNIP{Hybrids-Paper-Statements:thm:sri-ent1+1-1}{%
\isa{{\isasymlbrakk}\isaconst{sri{\isacharunderscore}{\kern0pt}host}\ \isavar{slt}\ \isavar{sR}\ \isavar{E}\ \isavar{ar}\ \isavar{lv}\ \isavar{ante}\ \isavar{X}{\isacharsemicolon}{\kern0pt}\ \isaconst{prf{\isacharunderscore}{\kern0pt}derives{\isachardot}{\kern0pt}entails}\ {\isacharparenleft}{\kern0pt}\isaconst{sri{\isacharunderscore}{\kern0pt}host{\isachardot}{\kern0pt}sri{\isacharunderscore}{\kern0pt}derives}\ \isavar{E}\ \isavar{ar}\ \isavar{ante}\ \isavar{X}\ \isavar{bnd}{\isacharparenright}{\kern0pt}\ \isavar{{\isasymGamma}{\isadigit{1}}{\isachardot}{\kern0pt}{\isadigit{0}}}\ \isavar{c{\isadigit{1}}{\isachardot}{\kern0pt}{\isadigit{0}}}{\isacharsemicolon}{\kern0pt}\ {\isasymAnd}\isabound{P}{\isachardot}{\kern0pt}\ \isabound{P}\ {\isasymC}{\isasymlbrakk}\isavar{{\isasymGamma}{\isadigit{1}}{\isachardot}{\kern0pt}{\isadigit{0}}}\ {\isasymturnstile}\ \isavar{c{\isadigit{1}}{\isachardot}{\kern0pt}{\isadigit{0}}}{\isasymrbrakk}\ {\isasymLongrightarrow}\ \isaconst{sri{\isacharunderscore}{\kern0pt}host{\isachardot}{\kern0pt}sri{\isacharunderscore}{\kern0pt}derives}\ \isavar{E}\ \isavar{ar}\ \isavar{ante}\ \isavar{X}\ \isavar{bnd}\ \isabound{P}\ \isavar{{\isasymGamma}}\ \isavar{c}{\isasymrbrakk}\ {\isasymLongrightarrow}\ \isaconst{prf{\isacharunderscore}{\kern0pt}derives{\isachardot}{\kern0pt}entails}\ {\isacharparenleft}{\kern0pt}\isaconst{sri{\isacharunderscore}{\kern0pt}host{\isachardot}{\kern0pt}sri{\isacharunderscore}{\kern0pt}derives}\ \isavar{E}\ \isavar{ar}\ \isavar{ante}\ \isavar{X}\ \isavar{bnd}{\isacharparenright}{\kern0pt}\ \isavar{{\isasymGamma}}\ \isavar{c}}%
}%
\SNIP{Hybrids-Paper-Statements:thm:sri-ent2+1-0}{%
\isakeywordONE{thm}\isamarkupfalse%
\ sri{\isacharunderscore}{\kern0pt}ent{\isadigit{2}}%
\isanewline%
}%
\SNIP{Hybrids-Paper-Statements:thm:sri-ent2+1-1}{%
\isa{{\isasymlbrakk}\isaconst{sri{\isacharunderscore}{\kern0pt}host}\ \isavar{slt}\ \isavar{sR}\ \isavar{E}\ \isavar{ar}\ \isavar{lv}\ \isavar{ante}\ \isavar{X}{\isacharsemicolon}{\kern0pt}\ \isaconst{prf{\isacharunderscore}{\kern0pt}derives{\isachardot}{\kern0pt}entails}\ {\isacharparenleft}{\kern0pt}\isaconst{sri{\isacharunderscore}{\kern0pt}host{\isachardot}{\kern0pt}sri{\isacharunderscore}{\kern0pt}derives}\ \isavar{E}\ \isavar{ar}\ \isavar{ante}\ \isavar{X}\ \isavar{bnd}{\isacharparenright}{\kern0pt}\ \isavar{{\isasymGamma}{\isadigit{1}}{\isachardot}{\kern0pt}{\isadigit{0}}}\ \isavar{c{\isadigit{1}}{\isachardot}{\kern0pt}{\isadigit{0}}}{\isacharsemicolon}{\kern0pt}\ \isaconst{prf{\isacharunderscore}{\kern0pt}derives{\isachardot}{\kern0pt}entails}\ {\isacharparenleft}{\kern0pt}\isaconst{sri{\isacharunderscore}{\kern0pt}host{\isachardot}{\kern0pt}sri{\isacharunderscore}{\kern0pt}derives}\ \isavar{E}\ \isavar{ar}\ \isavar{ante}\ \isavar{X}\ \isavar{bnd}{\isacharparenright}{\kern0pt}\ \isavar{{\isasymGamma}{\isadigit{2}}{\isachardot}{\kern0pt}{\isadigit{0}}}\ \isavar{c{\isadigit{2}}{\isachardot}{\kern0pt}{\isadigit{0}}}{\isacharsemicolon}{\kern0pt}\ {\isasymAnd}\isabound{P}{\isachardot}{\kern0pt}\ {\isasymlbrakk}\isabound{P}\ {\isasymC}{\isasymlbrakk}\isavar{{\isasymGamma}{\isadigit{1}}{\isachardot}{\kern0pt}{\isadigit{0}}}\ {\isasymturnstile}\ \isavar{c{\isadigit{1}}{\isachardot}{\kern0pt}{\isadigit{0}}}{\isasymrbrakk}{\isacharsemicolon}{\kern0pt}\ \isabound{P}\ {\isasymC}{\isasymlbrakk}\isavar{{\isasymGamma}{\isadigit{2}}{\isachardot}{\kern0pt}{\isadigit{0}}}\ {\isasymturnstile}\ \isavar{c{\isadigit{2}}{\isachardot}{\kern0pt}{\isadigit{0}}}{\isasymrbrakk}{\isasymrbrakk}\ {\isasymLongrightarrow}\ \isaconst{sri{\isacharunderscore}{\kern0pt}host{\isachardot}{\kern0pt}sri{\isacharunderscore}{\kern0pt}derives}\ \isavar{E}\ \isavar{ar}\ \isavar{ante}\ \isavar{X}\ \isavar{bnd}\ \isabound{P}\ \isavar{{\isasymGamma}}\ \isavar{c}{\isasymrbrakk}\ {\isasymLongrightarrow}\ \isaconst{prf{\isacharunderscore}{\kern0pt}derives{\isachardot}{\kern0pt}entails}\ {\isacharparenleft}{\kern0pt}\isaconst{sri{\isacharunderscore}{\kern0pt}host{\isachardot}{\kern0pt}sri{\isacharunderscore}{\kern0pt}derives}\ \isavar{E}\ \isavar{ar}\ \isavar{ante}\ \isavar{X}\ \isavar{bnd}{\isacharparenright}{\kern0pt}\ \isavar{{\isasymGamma}}\ \isavar{c}}%
}%
\SNIP{Hybrids-Paper-Statements:thm:sri-ent3+1-0}{%
\isakeywordONE{thm}\isamarkupfalse%
\ sri{\isacharunderscore}{\kern0pt}ent{\isadigit{3}}%
\isanewline%
}%
\SNIP{Hybrids-Paper-Statements:thm:sri-ent3+1-1}{%
\isa{{\isasymlbrakk}\isaconst{sri{\isacharunderscore}{\kern0pt}host}\ \isavar{slt}\ \isavar{sR}\ \isavar{E}\ \isavar{ar}\ \isavar{lv}\ \isavar{ante}\ \isavar{X}{\isacharsemicolon}{\kern0pt}\ \isaconst{prf{\isacharunderscore}{\kern0pt}derives{\isachardot}{\kern0pt}entails}\ {\isacharparenleft}{\kern0pt}\isaconst{sri{\isacharunderscore}{\kern0pt}host{\isachardot}{\kern0pt}sri{\isacharunderscore}{\kern0pt}derives}\ \isavar{E}\ \isavar{ar}\ \isavar{ante}\ \isavar{X}\ \isavar{bnd}{\isacharparenright}{\kern0pt}\ \isavar{{\isasymGamma}{\isadigit{1}}{\isachardot}{\kern0pt}{\isadigit{0}}}\ \isavar{c{\isadigit{1}}{\isachardot}{\kern0pt}{\isadigit{0}}}{\isacharsemicolon}{\kern0pt}\ \isaconst{prf{\isacharunderscore}{\kern0pt}derives{\isachardot}{\kern0pt}entails}\ {\isacharparenleft}{\kern0pt}\isaconst{sri{\isacharunderscore}{\kern0pt}host{\isachardot}{\kern0pt}sri{\isacharunderscore}{\kern0pt}derives}\ \isavar{E}\ \isavar{ar}\ \isavar{ante}\ \isavar{X}\ \isavar{bnd}{\isacharparenright}{\kern0pt}\ \isavar{{\isasymGamma}{\isadigit{2}}{\isachardot}{\kern0pt}{\isadigit{0}}}\ \isavar{c{\isadigit{2}}{\isachardot}{\kern0pt}{\isadigit{0}}}{\isacharsemicolon}{\kern0pt}\ \isaconst{prf{\isacharunderscore}{\kern0pt}derives{\isachardot}{\kern0pt}entails}\ {\isacharparenleft}{\kern0pt}\isaconst{sri{\isacharunderscore}{\kern0pt}host{\isachardot}{\kern0pt}sri{\isacharunderscore}{\kern0pt}derives}\ \isavar{E}\ \isavar{ar}\ \isavar{ante}\ \isavar{X}\ \isavar{bnd}{\isacharparenright}{\kern0pt}\ \isavar{{\isasymGamma}{\isadigit{3}}{\isachardot}{\kern0pt}{\isadigit{0}}}\ \isavar{c{\isadigit{3}}{\isachardot}{\kern0pt}{\isadigit{0}}}{\isacharsemicolon}{\kern0pt}\ {\isasymAnd}\isabound{P}{\isachardot}{\kern0pt}\ {\isasymlbrakk}\isabound{P}\ {\isasymC}{\isasymlbrakk}\isavar{{\isasymGamma}{\isadigit{1}}{\isachardot}{\kern0pt}{\isadigit{0}}}\ {\isasymturnstile}\ \isavar{c{\isadigit{1}}{\isachardot}{\kern0pt}{\isadigit{0}}}{\isasymrbrakk}{\isacharsemicolon}{\kern0pt}\ \isabound{P}\ {\isasymC}{\isasymlbrakk}\isavar{{\isasymGamma}{\isadigit{2}}{\isachardot}{\kern0pt}{\isadigit{0}}}\ {\isasymturnstile}\ \isavar{c{\isadigit{2}}{\isachardot}{\kern0pt}{\isadigit{0}}}{\isasymrbrakk}{\isacharsemicolon}{\kern0pt}\ \isabound{P}\ {\isasymC}{\isasymlbrakk}\isavar{{\isasymGamma}{\isadigit{3}}{\isachardot}{\kern0pt}{\isadigit{0}}}\ {\isasymturnstile}\ \isavar{c{\isadigit{3}}{\isachardot}{\kern0pt}{\isadigit{0}}}{\isasymrbrakk}{\isasymrbrakk}\ {\isasymLongrightarrow}\ \isaconst{sri{\isacharunderscore}{\kern0pt}host{\isachardot}{\kern0pt}sri{\isacharunderscore}{\kern0pt}derives}\ \isavar{E}\ \isavar{ar}\ \isavar{ante}\ \isavar{X}\ \isavar{bnd}\ \isabound{P}\ \isavar{{\isasymGamma}}\ \isavar{c}{\isasymrbrakk}\ {\isasymLongrightarrow}\ \isaconst{prf{\isacharunderscore}{\kern0pt}derives{\isachardot}{\kern0pt}entails}\ {\isacharparenleft}{\kern0pt}\isaconst{sri{\isacharunderscore}{\kern0pt}host{\isachardot}{\kern0pt}sri{\isacharunderscore}{\kern0pt}derives}\ \isavar{E}\ \isavar{ar}\ \isavar{ante}\ \isavar{X}\ \isavar{bnd}{\isacharparenright}{\kern0pt}\ \isavar{{\isasymGamma}}\ \isavar{c}}%
}%
\SNIP{Hybrids-Paper-Statements:thm:sri-ent-wff+1-0}{%
\isakeywordONE{thm}\isamarkupfalse%
\ sri{\isacharunderscore}{\kern0pt}ent{\isacharunderscore}{\kern0pt}wff%
\isanewline%
}%
\SNIP{Hybrids-Paper-Statements:thm:sri-ent-wff+1-1}{%
\isa{{\isasymlbrakk}\isaconst{sri{\isacharunderscore}{\kern0pt}host}\ \isavar{slt}\ \isavar{sR}\ \isavar{E}\ \isavar{ar}\ \isavar{lv}\ \isavar{ante}\ \isavar{X}{\isacharsemicolon}{\kern0pt}\ \isaconst{prf{\isacharunderscore}{\kern0pt}derives{\isachardot}{\kern0pt}entails}\ {\isacharparenleft}{\kern0pt}\isaconst{sri{\isacharunderscore}{\kern0pt}host{\isachardot}{\kern0pt}sri{\isacharunderscore}{\kern0pt}derives}\ \isavar{E}\ \isavar{ar}\ \isavar{ante}\ \isavar{X}\ \isavar{bnd}{\isacharparenright}{\kern0pt}\ \isavar{{\isasymGamma}}\ \isavar{c}{\isasymrbrakk}\ {\isasymLongrightarrow}\ \isaconst{wftx}\ \isavar{E}\ \isavar{c}}%
}%
\SNIP{Hybrids-Paper-Statements:thm:sri-eq-spine-R3+1-0}{%
\isakeywordONE{thm}\isamarkupfalse%
\ sri{\isacharunderscore}{\kern0pt}eq{\isacharunderscore}{\kern0pt}spine{\isacharunderscore}{\kern0pt}R{\isadigit{3}}%
\isanewline%
}%
\SNIP{Hybrids-Paper-Statements:thm:sri-eq-spine-R3+1-1}{%
\isa{{\isasymlbrakk}\isaconst{sri{\isacharunderscore}{\kern0pt}host}\ \isavar{slt}\ \isavar{sR}\ \isavar{E}\ \isavar{ar}\ \isavar{lv}\ \isavar{ante}\ \isavar{X}{\isacharsemicolon}{\kern0pt}\ \isaconst{prf{\isacharunderscore}{\kern0pt}derives{\isachardot}{\kern0pt}entails}\ {\isacharparenleft}{\kern0pt}\isaconst{sri{\isacharunderscore}{\kern0pt}host{\isachardot}{\kern0pt}sri{\isacharunderscore}{\kern0pt}derives}\ \isavar{E}\ \isavar{ar}\ \isavar{ante}\ \isavar{X}\ \isavar{bnd}{\isacharparenright}{\kern0pt}\ {\isasymemptyset}\ {\isacharparenleft}{\kern0pt}\isavar{m}\ \isactrlbold {\isacharequal}{\kern0pt}\ \isavar{x}{\isacharparenright}{\kern0pt}{\isacharsemicolon}{\kern0pt}\ \isaconst{prf{\isacharunderscore}{\kern0pt}derives{\isachardot}{\kern0pt}entails}\ {\isacharparenleft}{\kern0pt}\isaconst{sri{\isacharunderscore}{\kern0pt}host{\isachardot}{\kern0pt}sri{\isacharunderscore}{\kern0pt}derives}\ \isavar{E}\ \isavar{ar}\ \isavar{ante}\ \isavar{X}\ \isavar{bnd}{\isacharparenright}{\kern0pt}\ {\isasymemptyset}\ {\isacharparenleft}{\kern0pt}\isaconst{app{\isacharunderscore}{\kern0pt}spine}\ {\isacharparenleft}{\kern0pt}\isactrlbold R\ \isactrlbold {\isasymcdot}\ \isavar{g}\ \isactrlbold {\isasymcdot}\ \isavar{h}\ \isactrlbold {\isasymcdot}\ \isavar{x}{\isacharparenright}{\kern0pt}\ \isavar{us}\ \isactrlbold {\isacharequal}{\kern0pt}\ \isactrlbold n\isavar{r}{\isacharparenright}{\kern0pt}{\isacharsemicolon}{\kern0pt}\ \isaconst{wftx}\ \isavar{E}\ \isavar{g}{\isacharsemicolon}{\kern0pt}\ \isaconst{wftx}\ \isavar{E}\ \isavar{h}{\isacharsemicolon}{\kern0pt}\ {\isasymforall}\isabound{u}{\isasymin}\isaconst{set}\ \isavar{us}{\isachardot}{\kern0pt}\ \isaconst{wftx}\ \isavar{E}\ \isabound{u}{\isasymrbrakk}\ {\isasymLongrightarrow}\ \isaconst{prf{\isacharunderscore}{\kern0pt}derives{\isachardot}{\kern0pt}entails}\ {\isacharparenleft}{\kern0pt}\isaconst{sri{\isacharunderscore}{\kern0pt}host{\isachardot}{\kern0pt}sri{\isacharunderscore}{\kern0pt}derives}\ \isavar{E}\ \isavar{ar}\ \isavar{ante}\ \isavar{X}\ \isavar{bnd}{\isacharparenright}{\kern0pt}\ {\isasymemptyset}\ {\isacharparenleft}{\kern0pt}\isaconst{app{\isacharunderscore}{\kern0pt}spine}\ {\isacharparenleft}{\kern0pt}\isactrlbold R\ \isactrlbold {\isasymcdot}\ \isavar{g}\ \isactrlbold {\isasymcdot}\ \isavar{h}\ \isactrlbold {\isasymcdot}\ \isavar{m}{\isacharparenright}{\kern0pt}\ \isavar{us}\ \isactrlbold {\isacharequal}{\kern0pt}\ \isactrlbold n\isavar{r}{\isacharparenright}{\kern0pt}}%
}%
\SNIP{Hybrids-Paper-Statements:thm:sri-hokD+1-0}{%
\isakeywordONE{thm}\isamarkupfalse%
\ sri{\isacharunderscore}{\kern0pt}hokD%
\isanewline%
}%
\SNIP{Hybrids-Paper-Statements:thm:sri-hokD+1-1}{%
\isa{{\isasymlbrakk}\isaconst{sri{\isacharunderscore}{\kern0pt}host}\ \isavar{slt}\ \isavar{sR}\ \isavar{E}\ \isavar{ar}\ \isavar{lv}\ \isavar{ante}\ \isavar{X}{\isacharsemicolon}{\kern0pt}\ \isaconst{sri{\isacharunderscore}{\kern0pt}host{\isachardot}{\kern0pt}sri{\isacharunderscore}{\kern0pt}hok}\ \isavar{E}\ \isavar{ar}\ \isavar{ante}\ \isavar{X}\ \isavar{bnd}\ \isavar{t}\ \isavar{w}{\isacharsemicolon}{\kern0pt}\ {\isasymforall}\isabound{u}{\isasymin}\isaconst{set}\ \isavar{us}{\isachardot}{\kern0pt}\ \isaconst{wftx}\ \isavar{E}\ \isabound{u}{\isacharsemicolon}{\kern0pt}\ \isaconst{prf{\isacharunderscore}{\kern0pt}derives{\isachardot}{\kern0pt}entails}\ {\isacharparenleft}{\kern0pt}\isaconst{sri{\isacharunderscore}{\kern0pt}host{\isachardot}{\kern0pt}sri{\isacharunderscore}{\kern0pt}derives}\ \isavar{E}\ \isavar{ar}\ \isavar{ante}\ \isavar{X}\ \isavar{bnd}{\isacharparenright}{\kern0pt}\ {\isasymemptyset}\ {\isacharparenleft}{\kern0pt}\isaconst{app{\isacharunderscore}{\kern0pt}spine}\ {\isacharparenleft}{\kern0pt}\isaconst{kd{\isacharunderscore}{\kern0pt}canon}\ \isavar{w}{\isacharparenright}{\kern0pt}\ \isavar{us}\ \isactrlbold {\isacharequal}{\kern0pt}\ \isactrlbold n\isavar{m}{\isacharparenright}{\kern0pt}{\isasymrbrakk}\ {\isasymLongrightarrow}\ \isaconst{prf{\isacharunderscore}{\kern0pt}derives{\isachardot}{\kern0pt}entails}\ {\isacharparenleft}{\kern0pt}\isaconst{sri{\isacharunderscore}{\kern0pt}host{\isachardot}{\kern0pt}sri{\isacharunderscore}{\kern0pt}derives}\ \isavar{E}\ \isavar{ar}\ \isavar{ante}\ \isavar{X}\ \isavar{bnd}{\isacharparenright}{\kern0pt}\ {\isasymemptyset}\ {\isacharparenleft}{\kern0pt}\isaconst{app{\isacharunderscore}{\kern0pt}spine}\ \isavar{t}\ \isavar{us}\ \isactrlbold {\isacharequal}{\kern0pt}\ \isactrlbold n\isavar{m}{\isacharparenright}{\kern0pt}}%
}%
\SNIP{Hybrids-Paper-Statements:thm:grk-cfix-elim+1-0}{%
\isakeywordONE{thm}\isamarkupfalse%
\ grk{\isacharunderscore}{\kern0pt}cfix{\isacharunderscore}{\kern0pt}elim%
\isanewline%
}%
\SNIP{Hybrids-Paper-Statements:thm:grk-cfix-elim+1-1}{%
\isa{{\isasymlbrakk}\isaconst{sri{\isacharunderscore}{\kern0pt}host}\ \isavar{slt}\ \isavar{sR}\ \isavar{E}\ \isavar{ar}\ \isavar{lv}\ \isavar{ante}\ \isavar{X}{\isacharsemicolon}{\kern0pt}\ \isavar{k}\ {\isasymin}\ \isavar{E}{\isasymrbrakk}\ {\isasymLongrightarrow}\ \isaconst{prf{\isacharunderscore}{\kern0pt}derives{\isachardot}{\kern0pt}entails}\ {\isacharparenleft}{\kern0pt}\isaconst{sri{\isacharunderscore}{\kern0pt}host{\isachardot}{\kern0pt}sri{\isacharunderscore}{\kern0pt}derives}\ \isavar{E}\ \isavar{ar}\ \isavar{ante}\ \isavar{X}\ \isavar{bnd}{\isacharparenright}{\kern0pt}\ {\isacharparenleft}{\kern0pt}\isavar{ante}\ \isavar{k}\ {\isacharparenleft}{\kern0pt}\isaconst{replicate}\ {\isacharparenleft}{\kern0pt}\isavar{ar}\ \isavar{k}{\isacharparenright}{\kern0pt}\ {\isacharparenleft}{\kern0pt}\isaconst{sri{\isacharunderscore}{\kern0pt}host{\isachardot}{\kern0pt}grk{\isacharunderscore}{\kern0pt}cfix}\ \isavar{ar}\ \isavar{k}{\isacharparenright}{\kern0pt}{\isacharparenright}{\kern0pt}\ {\isasymtriangleright}\ \isaconst{sri{\isacharunderscore}{\kern0pt}host{\isachardot}{\kern0pt}grk{\isacharunderscore}{\kern0pt}cfix}\ \isavar{ar}\ \isavar{k}\ {\isasymtriangleright}\ \isavar{{\isasymGamma}}{\isacharparenright}{\kern0pt}\ {\isacharparenleft}{\kern0pt}\isactrlbold {\isadigit{0}}\ \isactrlbold {\isacharequal}{\kern0pt}\ \isactrlbold n{\isadigit{1}}{\isacharparenright}{\kern0pt}}%
}%
\SNIP{Hybrids-Paper-Statements:thm:grk-cfix-no-value+1-0}{%
\isakeywordONE{thm}\isamarkupfalse%
\ grk{\isacharunderscore}{\kern0pt}cfix{\isacharunderscore}{\kern0pt}no{\isacharunderscore}{\kern0pt}value%
\isanewline%
}%
\SNIP{Hybrids-Paper-Statements:thm:grk-cfix-no-value+1-1}{%
\isa{{\isasymlbrakk}\isaconst{sri{\isacharunderscore}{\kern0pt}host}\ \isavar{slt}\ \isavar{sR}\ \isavar{E}\ \isavar{ar}\ \isavar{lv}\ \isavar{ante}\ \isavar{X}{\isacharsemicolon}{\kern0pt}\ \isavar{k}\ {\isasymin}\ \isavar{E}{\isacharsemicolon}{\kern0pt}\ {\isadigit{0}}\ {\isacharless}{\kern0pt}\ \isavar{ar}\ \isavar{k}{\isasymrbrakk}\ {\isasymLongrightarrow}\ {\isasymnot}\ \isaconst{sri{\isacharunderscore}{\kern0pt}host{\isachardot}{\kern0pt}rko}\ \isavar{E}\ \isavar{ar}\ \isavar{lv}\ \isavar{ante}\ \isavar{X}\ \isavar{bnd}\ \isavar{L}\ \isavar{Kp}\ \isavar{s}\ {\isacharparenleft}{\kern0pt}\isaconst{sri{\isacharunderscore}{\kern0pt}host{\isachardot}{\kern0pt}grk{\isacharunderscore}{\kern0pt}cfix}\ \isavar{ar}\ \isavar{k}{\isacharparenright}{\kern0pt}\ \isavar{r}}%
}%
\SNIP{Hybrids-Paper-Statements:thm:sri-hstep-rev+1-0}{%
\isakeywordONE{thm}\isamarkupfalse%
\ sri{\isacharunderscore}{\kern0pt}hstep{\isacharunderscore}{\kern0pt}rev%
\isanewline%
}%
\SNIP{Hybrids-Paper-Statements:thm:sri-hstep-rev+1-1}{%
\isa{{\isasymlbrakk}\isaconst{sri{\isacharunderscore}{\kern0pt}host}\ \isavar{slt}\ \isavar{sR}\ \isavar{E}\ \isavar{ar}\ \isavar{lv}\ \isavar{ante}\ \isavar{X}{\isacharsemicolon}{\kern0pt}\ \isaconst{hstepx}\ \isavar{E}\ \isavar{c}\ \isavar{c{\isacharprime}{\kern0pt}}{\isasymrbrakk}\ {\isasymLongrightarrow}\ {\isacharparenleft}{\kern0pt}{\isasymforall}\isabound{s}\ \isabound{r}{\isachardot}{\kern0pt}\ \isaconst{sri{\isacharunderscore}{\kern0pt}host{\isachardot}{\kern0pt}rko}\ \isavar{E}\ \isavar{ar}\ \isavar{lv}\ \isavar{ante}\ \isavar{X}\ \isavar{bnd}\ \isavar{L}\ \isavar{Kp}\ \isabound{s}\ \isavar{c}\ \isabound{r}\ {\isasymlongrightarrow}\ {\isacharparenleft}{\kern0pt}{\isasymexists}\isabound{s{\isadigit{2}}}{\isachardot}{\kern0pt}\ \isaconst{sri{\isacharunderscore}{\kern0pt}host{\isachardot}{\kern0pt}rko}\ \isavar{E}\ \isavar{ar}\ \isavar{lv}\ \isavar{ante}\ \isavar{X}\ \isavar{bnd}\ \isavar{L}\ \isavar{Kp}\ \isabound{s{\isadigit{2}}}\ \isavar{c{\isacharprime}{\kern0pt}}\ \isabound{r}{\isacharparenright}{\kern0pt}{\isacharparenright}{\kern0pt}\ {\isasymand}\ {\isacharparenleft}{\kern0pt}{\isasymforall}\isabound{s}\ \isabound{w}{\isachardot}{\kern0pt}\ \isaconst{sri{\isacharunderscore}{\kern0pt}host{\isachardot}{\kern0pt}rkh}\ \isavar{E}\ \isavar{ar}\ \isavar{lv}\ \isavar{ante}\ \isavar{X}\ \isavar{bnd}\ \isavar{L}\ \isavar{Kp}\ \isabound{s}\ \isavar{c}\ \isabound{w}\ {\isasymlongrightarrow}\ {\isacharparenleft}{\kern0pt}{\isasymexists}\isabound{s{\isadigit{2}}}{\isachardot}{\kern0pt}\ \isaconst{sri{\isacharunderscore}{\kern0pt}host{\isachardot}{\kern0pt}rkh}\ \isavar{E}\ \isavar{ar}\ \isavar{lv}\ \isavar{ante}\ \isavar{X}\ \isavar{bnd}\ \isavar{L}\ \isavar{Kp}\ \isabound{s{\isadigit{2}}}\ \isavar{c{\isacharprime}{\kern0pt}}\ \isabound{w}{\isacharparenright}{\kern0pt}{\isacharparenright}{\kern0pt}}%
}%
\SNIP{Hybrids-Paper-Statements:thm:sri-hstep-rev-rko+1-0}{%
\isakeywordONE{thm}\isamarkupfalse%
\ sri{\isacharunderscore}{\kern0pt}hstep{\isacharunderscore}{\kern0pt}rev{\isacharunderscore}{\kern0pt}rko%
\isanewline%
}%
\SNIP{Hybrids-Paper-Statements:thm:sri-hstep-rev-rko+1-1}{%
\isa{{\isasymlbrakk}\isaconst{sri{\isacharunderscore}{\kern0pt}host}\ \isavar{slt}\ \isavar{sR}\ \isavar{E}\ \isavar{ar}\ \isavar{lv}\ \isavar{ante}\ \isavar{X}{\isacharsemicolon}{\kern0pt}\ \isaconst{hstepx}\ \isavar{E}\ \isavar{c}\ \isavar{c{\isacharprime}{\kern0pt}}{\isacharsemicolon}{\kern0pt}\ \isaconst{sri{\isacharunderscore}{\kern0pt}host{\isachardot}{\kern0pt}rko}\ \isavar{E}\ \isavar{ar}\ \isavar{lv}\ \isavar{ante}\ \isavar{X}\ \isavar{bnd}\ \isavar{L}\ \isavar{Kp}\ \isavar{s}\ \isavar{c}\ \isavar{r}{\isasymrbrakk}\ {\isasymLongrightarrow}\ {\isasymexists}\isabound{s{\isadigit{2}}}{\isachardot}{\kern0pt}\ \isaconst{sri{\isacharunderscore}{\kern0pt}host{\isachardot}{\kern0pt}rko}\ \isavar{E}\ \isavar{ar}\ \isavar{lv}\ \isavar{ante}\ \isavar{X}\ \isavar{bnd}\ \isavar{L}\ \isavar{Kp}\ \isabound{s{\isadigit{2}}}\ \isavar{c{\isacharprime}{\kern0pt}}\ \isavar{r}}%
}%
\SNIP{Hybrids-Paper-Statements:thm:sri-hstep-sim+1-0}{%
\isakeywordONE{thm}\isamarkupfalse%
\ sri{\isacharunderscore}{\kern0pt}hstep{\isacharunderscore}{\kern0pt}sim%
\isanewline%
}%
\SNIP{Hybrids-Paper-Statements:thm:sri-hstep-sim+1-1}{%
\isa{{\isasymlbrakk}\isaconst{sri{\isacharunderscore}{\kern0pt}host}\ \isavar{slt}\ \isavar{sR}\ \isavar{E}\ \isavar{ar}\ \isavar{lv}\ \isavar{ante}\ \isavar{X}{\isacharsemicolon}{\kern0pt}\ \isaconst{hstepx}\ \isavar{E}\ \isavar{c}\ \isavar{c{\isacharprime}{\kern0pt}}{\isasymrbrakk}\ {\isasymLongrightarrow}\ {\isacharparenleft}{\kern0pt}{\isasymforall}\isabound{s}\ \isabound{r}{\isachardot}{\kern0pt}\ \isaconst{sri{\isacharunderscore}{\kern0pt}host{\isachardot}{\kern0pt}rko}\ \isavar{E}\ \isavar{ar}\ \isavar{lv}\ \isavar{ante}\ \isavar{X}\ \isavar{bnd}\ \isavar{L}\ \isavar{Kp}\ \isabound{s}\ \isavar{c{\isacharprime}{\kern0pt}}\ \isabound{r}\ {\isasymlongrightarrow}\ {\isacharparenleft}{\kern0pt}{\isasymexists}\isabound{s{\isadigit{2}}}{\isachardot}{\kern0pt}\ \isaconst{sri{\isacharunderscore}{\kern0pt}host{\isachardot}{\kern0pt}rko}\ \isavar{E}\ \isavar{ar}\ \isavar{lv}\ \isavar{ante}\ \isavar{X}\ \isavar{bnd}\ \isavar{L}\ \isavar{Kp}\ \isabound{s{\isadigit{2}}}\ \isavar{c}\ \isabound{r}{\isacharparenright}{\kern0pt}{\isacharparenright}{\kern0pt}\ {\isasymand}\ {\isacharparenleft}{\kern0pt}{\isasymforall}\isabound{s}\ \isabound{w}{\isachardot}{\kern0pt}\ \isaconst{sri{\isacharunderscore}{\kern0pt}host{\isachardot}{\kern0pt}rkh}\ \isavar{E}\ \isavar{ar}\ \isavar{lv}\ \isavar{ante}\ \isavar{X}\ \isavar{bnd}\ \isavar{L}\ \isavar{Kp}\ \isabound{s}\ \isavar{c{\isacharprime}{\kern0pt}}\ \isabound{w}\ {\isasymlongrightarrow}\ {\isacharparenleft}{\kern0pt}{\isasymexists}\isabound{s{\isadigit{2}}}{\isachardot}{\kern0pt}\ \isaconst{sri{\isacharunderscore}{\kern0pt}host{\isachardot}{\kern0pt}rkh}\ \isavar{E}\ \isavar{ar}\ \isavar{lv}\ \isavar{ante}\ \isavar{X}\ \isavar{bnd}\ \isavar{L}\ \isavar{Kp}\ \isabound{s{\isadigit{2}}}\ \isavar{c}\ \isabound{w}{\isacharparenright}{\kern0pt}{\isacharparenright}{\kern0pt}}%
}%
\SNIP{Hybrids-Paper-Statements:thm:sri-hstepx-subf+1-0}{%
\isakeywordONE{thm}\isamarkupfalse%
\ sri{\isacharunderscore}{\kern0pt}hstepx{\isacharunderscore}{\kern0pt}subf%
\isanewline%
}%
\SNIP{Hybrids-Paper-Statements:thm:sri-hstepx-subf+1-1}{%
\isa{{\isasymlbrakk}\isaconst{sri{\isacharunderscore}{\kern0pt}host}\ \isavar{slt}\ \isavar{sR}\ \isavar{E}\ \isavar{ar}\ \isavar{lv}\ \isavar{ante}\ \isavar{X}{\isacharsemicolon}{\kern0pt}\ \isaconst{hstepx}\ \isavar{E}\ \isavar{c}\ \isavar{c{\isacharprime}{\kern0pt}}{\isacharsemicolon}{\kern0pt}\ {\isasymAnd}\isabound{v}{\isachardot}{\kern0pt}\ \isaconst{wftx}\ \isavar{E}\ {\isacharparenleft}{\kern0pt}\isavar{{\isasymsigma}}\ \isabound{v}{\isacharparenright}{\kern0pt}{\isasymrbrakk}\ {\isasymLongrightarrow}\ \isaconst{hstepx}\ \isavar{E}\ {\isacharparenleft}{\kern0pt}\isavar{{\isasymsigma}}\ {\isasymdownharpoonleft}\ \isavar{c}{\isacharparenright}{\kern0pt}\ {\isacharparenleft}{\kern0pt}\isavar{{\isasymsigma}}\ {\isasymdownharpoonleft}\ \isavar{c{\isacharprime}{\kern0pt}}{\isacharparenright}{\kern0pt}}%
}%
\SNIP{Hybrids-Paper-Statements:thm:sri-is-gcalc-sig+1-0}{%
\isakeywordONE{thm}\isamarkupfalse%
\ sri{\isacharunderscore}{\kern0pt}is{\isacharunderscore}{\kern0pt}gcalc{\isacharunderscore}{\kern0pt}sig%
\isanewline%
}%
\SNIP{Hybrids-Paper-Statements:thm:sri-is-gcalc-sig+1-1}{%
\isa{\isaconst{sri{\isacharunderscore}{\kern0pt}host}\ \isavar{slt}\ \isavar{sR}\ \isavar{E}\ \isavar{ar}\ \isavar{lv}\ \isavar{ante}\ \isavar{X}\ {\isasymLongrightarrow}\ \isaconst{gcalc{\isacharunderscore}{\kern0pt}sig}\ {\isacharparenleft}{\kern0pt}\isaconst{wftx}\ \isavar{E}{\isacharparenright}{\kern0pt}\ {\isacharparenleft}{\kern0pt}\isaconst{hstepx}\ \isavar{E}{\isacharparenright}{\kern0pt}\ {\isacharparenleft}{\kern0pt}\isaconst{prf{\isacharunderscore}{\kern0pt}derives{\isachardot}{\kern0pt}entails}\ {\isacharparenleft}{\kern0pt}\isaconst{sri{\isacharunderscore}{\kern0pt}host{\isachardot}{\kern0pt}sri{\isacharunderscore}{\kern0pt}derives}\ \isavar{E}\ \isavar{ar}\ \isavar{ante}\ \isavar{X}\ \isavar{bnd}{\isacharparenright}{\kern0pt}{\isacharparenright}{\kern0pt}}%
}%
\SNIP{Hybrids-Paper-Statements:thm:sri-lev-ex+1-0}{%
\isakeywordONE{thm}\isamarkupfalse%
\ sri{\isacharunderscore}{\kern0pt}lev{\isacharunderscore}{\kern0pt}ex%
\isanewline%
}%
\SNIP{Hybrids-Paper-Statements:thm:sri-lev-ex+1-1}{%
\isa{{\isasymlbrakk}\isaconst{sri{\isacharunderscore}{\kern0pt}host}\ \isavar{slt}\ \isavar{sR}\ \isavar{E}\ \isavar{ar}\ \isavar{lv}\ \isavar{ante}\ \isavar{X}{\isacharsemicolon}{\kern0pt}\ \isaconst{sri{\isacharunderscore}{\kern0pt}host{\isachardot}{\kern0pt}sri{\isacharunderscore}{\kern0pt}node}\ \isavar{E}\ \isavar{ar}\ \isavar{lv}\ \isavar{ante}\ \isavar{r}\ \isavar{{\isasympsi}}\ \isavar{k}\ \isavar{ns}{\isasymrbrakk}\ {\isasymLongrightarrow}\ {\isasymexists}\isabound{k{\isadigit{0}}}\ \isabound{ns{\isadigit{0}}}{\isachardot}{\kern0pt}\ \isaconst{sri{\isacharunderscore}{\kern0pt}host{\isachardot}{\kern0pt}sri{\isacharunderscore}{\kern0pt}node}\ \isavar{E}\ \isavar{ar}\ \isavar{lv}\ \isavar{ante}\ \isavar{r}\ \isavar{{\isasympsi}}\ \isabound{k{\isadigit{0}}}\ \isabound{ns{\isadigit{0}}}\ {\isasymand}\ \isaconst{sri{\isacharunderscore}{\kern0pt}host{\isachardot}{\kern0pt}sri{\isacharunderscore}{\kern0pt}sv}\ \isavar{ar}\ \isabound{k{\isadigit{0}}}\ \isabound{ns{\isadigit{0}}}\ {\isacharequal}{\kern0pt}\ \isaconst{sri{\isacharunderscore}{\kern0pt}host{\isachardot}{\kern0pt}sri{\isacharunderscore}{\kern0pt}lev}\ \isavar{slt}\ \isavar{E}\ \isavar{ar}\ \isavar{lv}\ \isavar{ante}\ \isavar{r}\ \isavar{{\isasympsi}}}%
}%
\SNIP{Hybrids-Paper-Statements:thm:sri-lev-le+1-0}{%
\isakeywordONE{thm}\isamarkupfalse%
\ sri{\isacharunderscore}{\kern0pt}lev{\isacharunderscore}{\kern0pt}le%
\isanewline%
}%
\SNIP{Hybrids-Paper-Statements:thm:sri-lev-le+1-1}{%
\isa{{\isasymlbrakk}\isaconst{sri{\isacharunderscore}{\kern0pt}host}\ \isavar{slt}\ \isavar{sR}\ \isavar{E}\ \isavar{ar}\ \isavar{lv}\ \isavar{ante}\ \isavar{X}{\isacharsemicolon}{\kern0pt}\ \isaconst{sri{\isacharunderscore}{\kern0pt}host{\isachardot}{\kern0pt}sri{\isacharunderscore}{\kern0pt}node}\ \isavar{E}\ \isavar{ar}\ \isavar{lv}\ \isavar{ante}\ \isavar{r}\ \isavar{{\isasympsi}}\ \isavar{k}\ \isavar{ns}{\isacharsemicolon}{\kern0pt}\ \isaconst{sri{\isacharunderscore}{\kern0pt}host{\isachardot}{\kern0pt}sri{\isacharunderscore}{\kern0pt}sv}\ \isavar{ar}\ \isavar{k}\ \isavar{ns}\ {\isasymin}\ \isaconst{sri{\isacharunderscore}{\kern0pt}ord{\isachardot}{\kern0pt}sri{\isacharunderscore}{\kern0pt}accs}\ \isavar{slt}\ \isavar{r}{\isasymrbrakk}\ {\isasymLongrightarrow}\ {\isasymnot}\ \isavar{slt}\ \isavar{r}\ {\isacharparenleft}{\kern0pt}\isaconst{sri{\isacharunderscore}{\kern0pt}host{\isachardot}{\kern0pt}sri{\isacharunderscore}{\kern0pt}sv}\ \isavar{ar}\ \isavar{k}\ \isavar{ns}{\isacharparenright}{\kern0pt}\ {\isacharparenleft}{\kern0pt}\isaconst{sri{\isacharunderscore}{\kern0pt}host{\isachardot}{\kern0pt}sri{\isacharunderscore}{\kern0pt}lev}\ \isavar{slt}\ \isavar{E}\ \isavar{ar}\ \isavar{lv}\ \isavar{ante}\ \isavar{r}\ \isavar{{\isasympsi}}{\isacharparenright}{\kern0pt}}%
}%
\SNIP{Hybrids-Paper-Statements:thm:sri-ltT-val+1-0}{%
\isakeywordONE{thm}\isamarkupfalse%
\ sri{\isacharunderscore}{\kern0pt}ltT{\isacharunderscore}{\kern0pt}val%
\isanewline%
}%
\SNIP{Hybrids-Paper-Statements:thm:sri-ltT-val+1-1}{%
\isa{\isaconst{sri{\isacharunderscore}{\kern0pt}host}\ \isavar{slt}\ \isavar{sR}\ \isavar{E}\ \isavar{ar}\ \isavar{lv}\ \isavar{ante}\ \isavar{X}\ {\isasymLongrightarrow}\ {\isasymexists}\isabound{s}{\isachardot}{\kern0pt}\ \isaconst{sri{\isacharunderscore}{\kern0pt}host{\isachardot}{\kern0pt}rko}\ \isavar{E}\ \isavar{ar}\ \isavar{lv}\ \isavar{ante}\ \isavar{X}\ \isavar{bnd}\ \isavar{L}\ \isavar{Kp}\ \isabound{s}\ {\isacharparenleft}{\kern0pt}\isaconst{sri{\isacharunderscore}{\kern0pt}ltT}\ {\isacharparenleft}{\kern0pt}\isactrlbold n\isavar{a}{\isacharparenright}{\kern0pt}\ {\isacharparenleft}{\kern0pt}\isactrlbold n\isavar{b}{\isacharparenright}{\kern0pt}{\isacharparenright}{\kern0pt}\ {\isasymlbrace}\isavar{a}\ {\isacharless}{\kern0pt}\ \isavar{b}{\isasymrbrace}}%
}%
\SNIP{Hybrids-Paper-Statements:thm:sri-lvl-up+1-0}{%
\isakeywordONE{thm}\isamarkupfalse%
\ sri{\isacharunderscore}{\kern0pt}lvl{\isacharunderscore}{\kern0pt}up%
\isanewline%
}%
\SNIP{Hybrids-Paper-Statements:thm:sri-lvl-up+1-1}{%
\isa{{\isasymlbrakk}\isaconst{sri{\isacharunderscore}{\kern0pt}host}\ \isavar{slt}\ \isavar{sR}\ \isavar{E}\ \isavar{ar}\ \isavar{lv}\ \isavar{ante}\ \isavar{X}{\isacharsemicolon}{\kern0pt}\ \isaconst{sri{\isacharunderscore}{\kern0pt}host{\isachardot}{\kern0pt}sri{\isacharunderscore}{\kern0pt}L}\ \isavar{slt}\ \isavar{E}\ \isavar{ar}\ \isavar{lv}\ \isavar{ante}\ \isavar{X}\ \isavar{bnd}\ {\isacharparenleft}{\kern0pt}\isavar{lv}\ \isavar{k}{\isacharparenright}{\kern0pt}\ \isavar{{\isasymphi}}{\isasymrbrakk}\ {\isasymLongrightarrow}\ {\isasymexists}\isabound{s}{\isachardot}{\kern0pt}\ \isaconst{sri{\isacharunderscore}{\kern0pt}host{\isachardot}{\kern0pt}rko}\ \isavar{E}\ \isavar{ar}\ \isavar{lv}\ \isavar{ante}\ \isavar{X}\ \isavar{bnd}\ {\isacharparenleft}{\kern0pt}\isaconst{sri{\isacharunderscore}{\kern0pt}host{\isachardot}{\kern0pt}sri{\isacharunderscore}{\kern0pt}L}\ \isavar{slt}\ \isavar{E}\ \isavar{ar}\ \isavar{lv}\ \isavar{ante}\ \isavar{X}\ \isavar{bnd}{\isacharparenright}{\kern0pt}\ {\isacharparenleft}{\kern0pt}{\isasymlambda}{\isacharunderscore}{\kern0pt}{\isachardot}{\kern0pt}\ \isaconst{True}{\isacharparenright}{\kern0pt}\ \isabound{s}\ \isavar{{\isasymphi}}\ {\isasymlbrace}\isaconst{True}{\isasymrbrace}}%
}%
\SNIP{Hybrids-Paper-Statements:thm:sri-ne-transport+1-0}{%
\isakeywordONE{thm}\isamarkupfalse%
\ sri{\isacharunderscore}{\kern0pt}ne{\isacharunderscore}{\kern0pt}transport%
\isanewline%
}%
\SNIP{Hybrids-Paper-Statements:thm:sri-ne-transport+1-1}{%
\isa{{\isasymlbrakk}\isaconst{sri{\isacharunderscore}{\kern0pt}host}\ \isavar{slt}\ \isavar{sR}\ \isavar{E}\ \isavar{ar}\ \isavar{lv}\ \isavar{ante}\ \isavar{X}{\isacharsemicolon}{\kern0pt}\ \isaconst{prf{\isacharunderscore}{\kern0pt}derives{\isachardot}{\kern0pt}entails}\ {\isacharparenleft}{\kern0pt}\isaconst{sri{\isacharunderscore}{\kern0pt}host{\isachardot}{\kern0pt}sri{\isacharunderscore}{\kern0pt}derives}\ \isavar{E}\ \isavar{ar}\ \isavar{ante}\ \isavar{X}\ \isavar{bnd}{\isacharparenright}{\kern0pt}\ \isavar{{\isasymGamma}}\ {\isacharparenleft}{\kern0pt}\isavar{a}\ \isactrlbold {\isacharequal}{\kern0pt}\ \isactrlbold n\isavar{j}{\isacharparenright}{\kern0pt}{\isacharsemicolon}{\kern0pt}\ \isaconst{prf{\isacharunderscore}{\kern0pt}derives{\isachardot}{\kern0pt}entails}\ {\isacharparenleft}{\kern0pt}\isaconst{sri{\isacharunderscore}{\kern0pt}host{\isachardot}{\kern0pt}sri{\isacharunderscore}{\kern0pt}derives}\ \isavar{E}\ \isavar{ar}\ \isavar{ante}\ \isavar{X}\ \isavar{bnd}{\isacharparenright}{\kern0pt}\ \isavar{{\isasymGamma}}\ {\isacharparenleft}{\kern0pt}\isavar{b}\ \isactrlbold {\isacharequal}{\kern0pt}\ \isactrlbold n\isavar{k}{\isacharparenright}{\kern0pt}{\isacharsemicolon}{\kern0pt}\ \isavar{j}\ {\isasymnoteq}\ \isavar{k}{\isacharsemicolon}{\kern0pt}\ \isaconst{wftx}\ \isavar{E}\ \isavar{a}{\isacharsemicolon}{\kern0pt}\ \isaconst{wftx}\ \isavar{E}\ \isavar{b}{\isasymrbrakk}\ {\isasymLongrightarrow}\ \isaconst{prf{\isacharunderscore}{\kern0pt}derives{\isachardot}{\kern0pt}entails}\ {\isacharparenleft}{\kern0pt}\isaconst{sri{\isacharunderscore}{\kern0pt}host{\isachardot}{\kern0pt}sri{\isacharunderscore}{\kern0pt}derives}\ \isavar{E}\ \isavar{ar}\ \isavar{ante}\ \isavar{X}\ \isavar{bnd}{\isacharparenright}{\kern0pt}\ \isavar{{\isasymGamma}}\ {\isacharparenleft}{\kern0pt}\isavar{a}\ \isactrlbold {\isasymnoteq}\ \isavar{b}{\isacharparenright}{\kern0pt}}%
}%
\SNIP{Hybrids-Paper-Statements:thm:sri-neq-not-false+1-0}{%
\isakeywordONE{thm}\isamarkupfalse%
\ sri{\isacharunderscore}{\kern0pt}neq{\isacharunderscore}{\kern0pt}not{\isacharunderscore}{\kern0pt}false%
\isanewline%
}%
\SNIP{Hybrids-Paper-Statements:thm:sri-neq-not-false+1-1}{%
\isa{{\isasymlbrakk}\isaconst{sri{\isacharunderscore}{\kern0pt}host}\ \isavar{slt}\ \isavar{sR}\ \isavar{E}\ \isavar{ar}\ \isavar{lv}\ \isavar{ante}\ \isavar{X}{\isacharsemicolon}{\kern0pt}\ \isavar{m}\ {\isasymnoteq}\ \isavar{k}{\isasymrbrakk}\ {\isasymLongrightarrow}\ {\isasymnot}\ \isaconst{sri{\isacharunderscore}{\kern0pt}host{\isachardot}{\kern0pt}rko}\ \isavar{E}\ \isavar{ar}\ \isavar{lv}\ \isavar{ante}\ \isavar{X}\ \isavar{bnd}\ \isavar{L}\ \isavar{Kp}\ \isavar{s}\ {\isacharparenleft}{\kern0pt}\isactrlbold {\isasymnot}\isactrlbold n\isavar{m}\ \isactrlbold {\isacharequal}{\kern0pt}\ \isactrlbold n\isavar{k}{\isacharparenright}{\kern0pt}\ {\isasymlbrace}\isaconst{False}{\isasymrbrace}}%
}%
\SNIP{Hybrids-Paper-Statements:thm:sri-neq-val+1-0}{%
\isakeywordONE{thm}\isamarkupfalse%
\ sri{\isacharunderscore}{\kern0pt}neq{\isacharunderscore}{\kern0pt}val%
\isanewline%
}%
\SNIP{Hybrids-Paper-Statements:thm:sri-neq-val+1-1}{%
\isa{{\isasymlbrakk}\isaconst{sri{\isacharunderscore}{\kern0pt}host}\ \isavar{slt}\ \isavar{sR}\ \isavar{E}\ \isavar{ar}\ \isavar{lv}\ \isavar{ante}\ \isavar{X}{\isacharsemicolon}{\kern0pt}\ \isavar{m}\ {\isasymnoteq}\ \isavar{k}{\isasymrbrakk}\ {\isasymLongrightarrow}\ {\isasymexists}\isabound{s}{\isachardot}{\kern0pt}\ \isaconst{sri{\isacharunderscore}{\kern0pt}host{\isachardot}{\kern0pt}rko}\ \isavar{E}\ \isavar{ar}\ \isavar{lv}\ \isavar{ante}\ \isavar{X}\ \isavar{bnd}\ \isavar{L}\ \isavar{Kp}\ \isabound{s}\ {\isacharparenleft}{\kern0pt}\isactrlbold {\isasymnot}\isactrlbold n\isavar{m}\ \isactrlbold {\isacharequal}{\kern0pt}\ \isactrlbold n\isavar{k}{\isacharparenright}{\kern0pt}\ {\isasymlbrace}\isaconst{True}{\isasymrbrace}}%
}%
\SNIP{Hybrids-Paper-Statements:thm:sri-num-ne+1-0}{%
\isakeywordONE{thm}\isamarkupfalse%
\ sri{\isacharunderscore}{\kern0pt}num{\isacharunderscore}{\kern0pt}ne%
\isanewline%
}%
\SNIP{Hybrids-Paper-Statements:thm:sri-num-ne+1-1}{%
\isa{{\isasymlbrakk}\isaconst{sri{\isacharunderscore}{\kern0pt}host}\ \isavar{slt}\ \isavar{sR}\ \isavar{E}\ \isavar{ar}\ \isavar{lv}\ \isavar{ante}\ \isavar{X}{\isacharsemicolon}{\kern0pt}\ \isavar{j}\ {\isasymnoteq}\ \isavar{k}{\isasymrbrakk}\ {\isasymLongrightarrow}\ \isaconst{prf{\isacharunderscore}{\kern0pt}derives{\isachardot}{\kern0pt}entails}\ {\isacharparenleft}{\kern0pt}\isaconst{sri{\isacharunderscore}{\kern0pt}host{\isachardot}{\kern0pt}sri{\isacharunderscore}{\kern0pt}derives}\ \isavar{E}\ \isavar{ar}\ \isavar{ante}\ \isavar{X}\ \isavar{bnd}{\isacharparenright}{\kern0pt}\ \isavar{{\isasymGamma}}\ {\isacharparenleft}{\kern0pt}\isactrlbold n\isavar{j}\ \isactrlbold {\isasymnoteq}\ \isactrlbold n\isavar{k}{\isacharparenright}{\kern0pt}}%
}%
\SNIP{Hybrids-Paper-Statements:thm:sri-ri-value+1-0}{%
\isakeywordONE{thm}\isamarkupfalse%
\ sri{\isacharunderscore}{\kern0pt}ri{\isacharunderscore}{\kern0pt}value%
\isanewline%
}%
\SNIP{Hybrids-Paper-Statements:thm:sri-ri-value+1-1}{%
\isa{{\isasymlbrakk}\isaconst{sri{\isacharunderscore}{\kern0pt}host}\ \isavar{slt}\ \isavar{sR}\ \isavar{E}\ \isavar{ar}\ \isavar{lv}\ \isavar{ante}\ \isavar{X}{\isacharsemicolon}{\kern0pt}\ \isavar{k}\ {\isasymin}\ \isavar{E}{\isacharsemicolon}{\kern0pt}\ \isaconst{sri{\isacharunderscore}{\kern0pt}host{\isachardot}{\kern0pt}rko}\ \isavar{E}\ \isavar{ar}\ \isavar{lv}\ \isavar{ante}\ \isavar{X}\ \isavar{bnd}\ \isavar{L}\ \isavar{Kp}\ \isavar{s}\ {\isacharparenleft}{\kern0pt}\isaconst{sri{\isacharunderscore}{\kern0pt}F}\ \isavar{k}\ \isavar{ts}\ \isavar{b}{\isacharparenright}{\kern0pt}\ \isavar{r}{\isasymrbrakk}\ {\isasymLongrightarrow}\ \isavar{r}\ {\isacharequal}{\kern0pt}\ {\isasymlbrace}\isaconst{True}{\isasymrbrace}}%
}%
\SNIP{Hybrids-Paper-Statements:thm:sri-s-nat-ind-sig+1-0}{%
\isakeywordONE{thm}\isamarkupfalse%
\ sri{\isacharunderscore}{\kern0pt}s{\isacharunderscore}{\kern0pt}nat{\isacharunderscore}{\kern0pt}ind{\isacharunderscore}{\kern0pt}sig%
\isanewline%
}%
\SNIP{Hybrids-Paper-Statements:thm:sri-s-nat-ind-sig+1-1}{%
\isa{{\isasymlbrakk}\isaconst{sri{\isacharunderscore}{\kern0pt}host}\ \isavar{slt}\ \isavar{sR}\ \isavar{E}\ \isavar{ar}\ \isavar{lv}\ \isavar{ante}\ \isavar{X}{\isacharsemicolon}{\kern0pt}\ \isaconst{prf{\isacharunderscore}{\kern0pt}derives{\isachardot}{\kern0pt}entails}\ {\isacharparenleft}{\kern0pt}\isaconst{sri{\isacharunderscore}{\kern0pt}host{\isachardot}{\kern0pt}sri{\isacharunderscore}{\kern0pt}derives}\ \isavar{E}\ \isavar{ar}\ \isavar{ante}\ \isavar{X}\ \isavar{bnd}{\isacharparenright}{\kern0pt}\ \isavar{{\isasymGamma}}\ {\isacharparenleft}{\kern0pt}{\isacharbrackleft}{\kern0pt}\isavar{i}{\isasymZpinj}\isactrlbold {\isadigit{0}}{\isacharbrackright}{\kern0pt}\isavar{c}{\isacharparenright}{\kern0pt}{\isacharsemicolon}{\kern0pt}\ \isaconst{prf{\isacharunderscore}{\kern0pt}derives{\isachardot}{\kern0pt}entails}\ {\isacharparenleft}{\kern0pt}\isaconst{sri{\isacharunderscore}{\kern0pt}host{\isachardot}{\kern0pt}sri{\isacharunderscore}{\kern0pt}derives}\ \isavar{E}\ \isavar{ar}\ \isavar{ante}\ \isavar{X}\ \isavar{bnd}{\isacharparenright}{\kern0pt}\ {\isacharparenleft}{\kern0pt}\isaconst{trmVar}\ \isavar{i}\ \isactrlbold N\ {\isasymtriangleright}\ \isavar{c}\ {\isasymtriangleright}\ \isavar{{\isasymGamma}}{\isacharparenright}{\kern0pt}\ {\isacharparenleft}{\kern0pt}{\isacharbrackleft}{\kern0pt}\isavar{i}{\isasymZpinj}\isactrlbold S\ \isaconst{trmVar}\ \isavar{i}{\isacharbrackright}{\kern0pt}\isavar{c}{\isacharparenright}{\kern0pt}{\isacharsemicolon}{\kern0pt}\ \isaconst{prf{\isacharunderscore}{\kern0pt}derives{\isachardot}{\kern0pt}entails}\ {\isacharparenleft}{\kern0pt}\isaconst{sri{\isacharunderscore}{\kern0pt}host{\isachardot}{\kern0pt}sri{\isacharunderscore}{\kern0pt}derives}\ \isavar{E}\ \isavar{ar}\ \isavar{ante}\ \isavar{X}\ \isavar{bnd}{\isacharparenright}{\kern0pt}\ \isavar{{\isasymGamma}}\ {\isacharparenleft}{\kern0pt}\isavar{a}\ \isactrlbold N{\isacharparenright}{\kern0pt}{\isacharsemicolon}{\kern0pt}\ \isaconst{wftx}\ \isavar{E}\ \isavar{c}{\isacharsemicolon}{\kern0pt}\ {\isasymnot}\ \isaconst{free}\ \isavar{i}\ \isavar{{\isasymGamma}}{\isasymrbrakk}\ {\isasymLongrightarrow}\ \isaconst{prf{\isacharunderscore}{\kern0pt}derives{\isachardot}{\kern0pt}entails}\ {\isacharparenleft}{\kern0pt}\isaconst{sri{\isacharunderscore}{\kern0pt}host{\isachardot}{\kern0pt}sri{\isacharunderscore}{\kern0pt}derives}\ \isavar{E}\ \isavar{ar}\ \isavar{ante}\ \isavar{X}\ \isavar{bnd}{\isacharparenright}{\kern0pt}\ \isavar{{\isasymGamma}}\ {\isacharparenleft}{\kern0pt}{\isacharbrackleft}{\kern0pt}\isavar{i}{\isasymZpinj}\isavar{a}{\isacharbrackright}{\kern0pt}\isavar{c}{\isacharparenright}{\kern0pt}}%
}%
\SNIP{Hybrids-Paper-Statements:thm:sri-s-not-allE+1-0}{%
\isakeywordONE{thm}\isamarkupfalse%
\ sri{\isacharunderscore}{\kern0pt}s{\isacharunderscore}{\kern0pt}not{\isacharunderscore}{\kern0pt}allE%
\isanewline%
}%
\SNIP{Hybrids-Paper-Statements:thm:sri-s-not-allE+1-1}{%
\isa{{\isasymlbrakk}\isaconst{sri{\isacharunderscore}{\kern0pt}host}\ \isavar{slt}\ \isavar{sR}\ \isavar{E}\ \isavar{ar}\ \isavar{lv}\ \isavar{ante}\ \isavar{X}{\isacharsemicolon}{\kern0pt}\ \isaconst{prf{\isacharunderscore}{\kern0pt}derives{\isachardot}{\kern0pt}entails}\ {\isacharparenleft}{\kern0pt}\isaconst{sri{\isacharunderscore}{\kern0pt}host{\isachardot}{\kern0pt}sri{\isacharunderscore}{\kern0pt}derives}\ \isavar{E}\ \isavar{ar}\ \isavar{ante}\ \isavar{X}\ \isavar{bnd}{\isacharparenright}{\kern0pt}\ \isavar{{\isasymGamma}}\ {\isacharparenleft}{\kern0pt}\isactrlbold {\isasymnot}\isactrlbold A\ \isactrlbold {\isasymcdot}\ \isavar{f}{\isacharparenright}{\kern0pt}{\isacharsemicolon}{\kern0pt}\ \isaconst{prf{\isacharunderscore}{\kern0pt}derives{\isachardot}{\kern0pt}entails}\ {\isacharparenleft}{\kern0pt}\isaconst{sri{\isacharunderscore}{\kern0pt}host{\isachardot}{\kern0pt}sri{\isacharunderscore}{\kern0pt}derives}\ \isavar{E}\ \isavar{ar}\ \isavar{ante}\ \isavar{X}\ \isavar{bnd}{\isacharparenright}{\kern0pt}\ {\isacharparenleft}{\kern0pt}\isactrlbold v\isactrlsub {\isadigit{0}}\ \isactrlbold N\ {\isasymtriangleright}\ \isactrlbold {\isasymnot}{\isacharparenleft}{\kern0pt}{\isasymupharpoonleft}\isavar{f}{\isacharparenright}{\kern0pt}\ \isactrlbold {\isasymcdot}\ \isactrlbold v\isactrlsub {\isadigit{0}}\ {\isasymtriangleright}\ {\isasymupharpoonleft}\isavar{{\isasymGamma}}{\isacharparenright}{\kern0pt}\ {\isacharparenleft}{\kern0pt}{\isasymupharpoonleft}\isavar{c}{\isacharparenright}{\kern0pt}{\isasymrbrakk}\ {\isasymLongrightarrow}\ \isaconst{prf{\isacharunderscore}{\kern0pt}derives{\isachardot}{\kern0pt}entails}\ {\isacharparenleft}{\kern0pt}\isaconst{sri{\isacharunderscore}{\kern0pt}host{\isachardot}{\kern0pt}sri{\isacharunderscore}{\kern0pt}derives}\ \isavar{E}\ \isavar{ar}\ \isavar{ante}\ \isavar{X}\ \isavar{bnd}{\isacharparenright}{\kern0pt}\ \isavar{{\isasymGamma}}\ \isavar{c}}%
}%
\SNIP{Hybrids-Paper-Statements:thm:sri-s-sub1+1-0}{%
\isakeywordONE{thm}\isamarkupfalse%
\ sri{\isacharunderscore}{\kern0pt}s{\isacharunderscore}{\kern0pt}sub{\isadigit{1}}%
\isanewline%
}%
\SNIP{Hybrids-Paper-Statements:thm:sri-s-sub1+1-1}{%
\isa{{\isasymlbrakk}\isaconst{sri{\isacharunderscore}{\kern0pt}host}\ \isavar{slt}\ \isavar{sR}\ \isavar{E}\ \isavar{ar}\ \isavar{lv}\ \isavar{ante}\ \isavar{X}{\isacharsemicolon}{\kern0pt}\ \isaconst{prf{\isacharunderscore}{\kern0pt}derives{\isachardot}{\kern0pt}entails}\ {\isacharparenleft}{\kern0pt}\isaconst{sri{\isacharunderscore}{\kern0pt}host{\isachardot}{\kern0pt}sri{\isacharunderscore}{\kern0pt}derives}\ \isavar{E}\ \isavar{ar}\ \isavar{ante}\ \isavar{X}\ \isavar{bnd}{\isacharparenright}{\kern0pt}\ \isavar{{\isasymGamma}}\ \isavar{c}{\isacharsemicolon}{\kern0pt}\ \isaconst{wfcW}\ {\isacharparenleft}{\kern0pt}\isaconst{wftx}\ \isavar{E}{\isacharparenright}{\kern0pt}\ \isavar{{\isasymGamma}}{\isacharsemicolon}{\kern0pt}\ \isaconst{wftx}\ \isavar{E}\ \isavar{s}{\isasymrbrakk}\ {\isasymLongrightarrow}\ \isaconst{prf{\isacharunderscore}{\kern0pt}derives{\isachardot}{\kern0pt}entails}\ {\isacharparenleft}{\kern0pt}\isaconst{sri{\isacharunderscore}{\kern0pt}host{\isachardot}{\kern0pt}sri{\isacharunderscore}{\kern0pt}derives}\ \isavar{E}\ \isavar{ar}\ \isavar{ante}\ \isavar{X}\ \isavar{bnd}{\isacharparenright}{\kern0pt}\ {\isacharparenleft}{\kern0pt}{\isacharbrackleft}{\kern0pt}\isavar{v}{\isasymZpinj}\isavar{s}{\isacharbrackright}{\kern0pt}\isavar{{\isasymGamma}}{\isacharparenright}{\kern0pt}\ {\isacharparenleft}{\kern0pt}{\isacharbrackleft}{\kern0pt}\isavar{v}{\isasymZpinj}\isavar{s}{\isacharbrackright}{\kern0pt}\isavar{c}{\isacharparenright}{\kern0pt}}%
}%
\SNIP{Hybrids-Paper-Statements:thm:sri-spine-no-hstep+1-0}{%
\isakeywordONE{thm}\isamarkupfalse%
\ sri{\isacharunderscore}{\kern0pt}spine{\isacharunderscore}{\kern0pt}no{\isacharunderscore}{\kern0pt}hstep%
\isanewline%
}%
\SNIP{Hybrids-Paper-Statements:thm:sri-spine-no-hstep+1-1}{%
\isa{{\isasymlbrakk}\isaconst{sri{\isacharunderscore}{\kern0pt}host}\ \isavar{slt}\ \isavar{sR}\ \isavar{E}\ \isavar{ar}\ \isavar{lv}\ \isavar{ante}\ \isavar{X}{\isacharsemicolon}{\kern0pt}\ \isavar{k}\ {\isasymin}\ \isavar{E}{\isacharsemicolon}{\kern0pt}\ \isaconst{hstepx}\ \isavar{E}\ \isavar{c}\ \isavar{c{\isacharprime}{\kern0pt}}{\isasymrbrakk}\ {\isasymLongrightarrow}\ \isavar{c}\ {\isasymnoteq}\ \isaconst{app{\isacharunderscore}{\kern0pt}spine}\ {\isacharparenleft}{\kern0pt}\isaconst{sri{\isacharunderscore}{\kern0pt}c}\ \isavar{k}{\isacharparenright}{\kern0pt}\ \isavar{ts}}%
}%
\SNIP{Hybrids-Paper-Statements:thm:sri-subf+1-0}{%
\isakeywordONE{thm}\isamarkupfalse%
\ sri{\isacharunderscore}{\kern0pt}subf%
\isanewline%
}%
\SNIP{Hybrids-Paper-Statements:thm:sri-subf+1-1}{%
\isa{{\isasymlbrakk}\isaconst{sri{\isacharunderscore}{\kern0pt}host}\ \isavar{slt}\ \isavar{sR}\ \isavar{E}\ \isavar{ar}\ \isavar{lv}\ \isavar{ante}\ \isavar{X}{\isacharsemicolon}{\kern0pt}\ \isaconst{sri{\isacharunderscore}{\kern0pt}host{\isachardot}{\kern0pt}rkh}\ \isavar{E}\ \isavar{ar}\ \isavar{lv}\ \isavar{ante}\ \isavar{X}\ \isavar{bnd}\ \isavar{L}\ \isavar{Kp}\ \isavar{s}\ \isavar{t}\ \isavar{w}{\isasymrbrakk}\ {\isasymLongrightarrow}\ {\isasymforall}\isabound{{\isasymsigma}}{\isachardot}{\kern0pt}\ \isaconst{sri{\isacharunderscore}{\kern0pt}host{\isachardot}{\kern0pt}sri{\isacharunderscore}{\kern0pt}ws}\ \isavar{E}\ \isabound{{\isasymsigma}}\ {\isasymlongrightarrow}\ {\isacharparenleft}{\kern0pt}{\isasymexists}\isabound{s{\isadigit{2}}}{\isachardot}{\kern0pt}\ \isaconst{sri{\isacharunderscore}{\kern0pt}host{\isachardot}{\kern0pt}rkh}\ \isavar{E}\ \isavar{ar}\ \isavar{lv}\ \isavar{ante}\ \isavar{X}\ \isavar{bnd}\ \isavar{L}\ \isavar{Kp}\ \isabound{s{\isadigit{2}}}\ {\isacharparenleft}{\kern0pt}\isabound{{\isasymsigma}}\ {\isasymdownharpoonleft}\ \isavar{t}{\isacharparenright}{\kern0pt}\ {\isacharparenleft}{\kern0pt}\isaconst{kdsubf}\ \isabound{{\isasymsigma}}\ \isavar{w}{\isacharparenright}{\kern0pt}{\isacharparenright}{\kern0pt}\isasep\isanewline%
}%
\SNIP{Hybrids-Paper-Statements:thm:sri-subf+1-2}{%
{\isasymlbrakk}\isaconst{sri{\isacharunderscore}{\kern0pt}host}\ \isavar{slt}\ \isavar{sR}\ \isavar{E}\ \isavar{ar}\ \isavar{lv}\ \isavar{ante}\ \isavar{X}{\isacharsemicolon}{\kern0pt}\ \isaconst{sri{\isacharunderscore}{\kern0pt}host{\isachardot}{\kern0pt}rko}\ \isavar{E}\ \isavar{ar}\ \isavar{lv}\ \isavar{ante}\ \isavar{X}\ \isavar{bnd}\ \isavar{L}\ \isavar{Kp}\ \isavar{s}\ \isavar{t}\ \isavar{r}{\isasymrbrakk}\ {\isasymLongrightarrow}\ {\isasymforall}\isabound{{\isasymsigma}}{\isachardot}{\kern0pt}\ \isaconst{sri{\isacharunderscore}{\kern0pt}host{\isachardot}{\kern0pt}sri{\isacharunderscore}{\kern0pt}ws}\ \isavar{E}\ \isabound{{\isasymsigma}}\ {\isasymlongrightarrow}\ {\isacharparenleft}{\kern0pt}{\isasymexists}\isabound{s{\isadigit{2}}}{\isachardot}{\kern0pt}\ \isaconst{sri{\isacharunderscore}{\kern0pt}host{\isachardot}{\kern0pt}rko}\ \isavar{E}\ \isavar{ar}\ \isavar{lv}\ \isavar{ante}\ \isavar{X}\ \isavar{bnd}\ \isavar{L}\ \isavar{Kp}\ \isabound{s{\isadigit{2}}}\ {\isacharparenleft}{\kern0pt}\isabound{{\isasymsigma}}\ {\isasymdownharpoonleft}\ \isavar{t}{\isacharparenright}{\kern0pt}\ \isavar{r}{\isacharparenright}{\kern0pt}}%
}%
\SNIP{Hybrids-Paper-Statements:thm:sri-tru-N+1-0}{%
\isakeywordONE{thm}\isamarkupfalse%
\ sri{\isacharunderscore}{\kern0pt}tru{\isacharunderscore}{\kern0pt}N%
\isanewline%
}%
\SNIP{Hybrids-Paper-Statements:thm:sri-tru-N+1-1}{%
\isa{\isaconst{sri{\isacharunderscore}{\kern0pt}host}\ \isavar{slt}\ \isavar{sR}\ \isavar{E}\ \isavar{ar}\ \isavar{lv}\ \isavar{ante}\ \isavar{X}\ {\isasymLongrightarrow}\ {\isacharparenleft}{\kern0pt}{\isasymexists}\isabound{s}{\isachardot}{\kern0pt}\ \isaconst{sri{\isacharunderscore}{\kern0pt}host{\isachardot}{\kern0pt}rko}\ \isavar{E}\ \isavar{ar}\ \isavar{lv}\ \isavar{ante}\ \isavar{X}\ \isavar{bnd}\ \isavar{L}\ \isavar{Kp}\ \isabound{s}\ {\isacharparenleft}{\kern0pt}\isavar{t}\ \isactrlbold N{\isacharparenright}{\kern0pt}\ {\isasymlbrace}\isaconst{True}{\isasymrbrace}{\isacharparenright}{\kern0pt}\ {\isacharequal}{\kern0pt}\ {\isacharparenleft}{\kern0pt}{\isasymexists}\isabound{s}\ \isabound{n}{\isachardot}{\kern0pt}\ \isaconst{sri{\isacharunderscore}{\kern0pt}host{\isachardot}{\kern0pt}rko}\ \isavar{E}\ \isavar{ar}\ \isavar{lv}\ \isavar{ante}\ \isavar{X}\ \isavar{bnd}\ \isavar{L}\ \isavar{Kp}\ \isabound{s}\ \isavar{t}\ \isabound{n}{\isacharparenright}{\kern0pt}}%
}%
\SNIP{Hybrids-Paper-Statements:thm:sri-valid-all+1-0}{%
\isakeywordONE{thm}\isamarkupfalse%
\ sri{\isacharunderscore}{\kern0pt}valid{\isacharunderscore}{\kern0pt}all%
\isanewline%
}%
\SNIP{Hybrids-Paper-Statements:thm:sri-valid-all+1-1}{%
\isa{{\isasymlbrakk}\isaconst{sri{\isacharunderscore}{\kern0pt}host}\ \isavar{slt}\ \isavar{sR}\ \isavar{E}\ \isavar{ar}\ \isavar{lv}\ \isavar{ante}\ \isavar{X}{\isacharsemicolon}{\kern0pt}\ {\isasymforall}\isabound{j}{\isasymin}\isaconst{set}\ \isavar{Js}{\isachardot}{\kern0pt}\ \isaconst{prf{\isacharunderscore}{\kern0pt}derives{\isachardot}{\kern0pt}entails}\ {\isacharparenleft}{\kern0pt}\isaconst{sri{\isacharunderscore}{\kern0pt}host{\isachardot}{\kern0pt}sri{\isacharunderscore}{\kern0pt}derives}\ \isavar{E}\ \isavar{ar}\ \isavar{ante}\ \isavar{X}\ \isavar{bnd}{\isacharparenright}{\kern0pt}\ {\isacharparenleft}{\kern0pt}\isaconst{fst}\ \isabound{j}{\isacharparenright}{\kern0pt}\ {\isacharparenleft}{\kern0pt}\isaconst{snd}\ \isabound{j}{\isacharparenright}{\kern0pt}{\isasymrbrakk}\ {\isasymLongrightarrow}\ {\isasymexists}\isabound{P}{\isachardot}{\kern0pt}\ \isaconst{prf{\isacharunderscore}{\kern0pt}derives{\isachardot}{\kern0pt}valid}\ {\isacharparenleft}{\kern0pt}\isaconst{sri{\isacharunderscore}{\kern0pt}host{\isachardot}{\kern0pt}sri{\isacharunderscore}{\kern0pt}derives}\ \isavar{E}\ \isavar{ar}\ \isavar{ante}\ \isavar{X}\ \isavar{bnd}{\isacharparenright}{\kern0pt}\ \isabound{P}\ {\isasymand}\ {\isacharparenleft}{\kern0pt}{\isasymforall}\isabound{j}{\isasymin}\isaconst{set}\ \isavar{Js}{\isachardot}{\kern0pt}\ \isabound{P}\ {\isasymC}{\isasymlbrakk}\isaconst{fst}\ \isabound{j}\ {\isasymturnstile}\ \isaconst{snd}\ \isabound{j}{\isasymrbrakk}{\isacharparenright}{\kern0pt}}%
}%
\SNIP{Hybrids-Paper-Statements:thm:sri-valid-rga+1-0}{%
\isakeywordONE{thm}\isamarkupfalse%
\ sri{\isacharunderscore}{\kern0pt}valid{\isacharunderscore}{\kern0pt}rga%
\isanewline%
}%
\SNIP{Hybrids-Paper-Statements:thm:sri-valid-rga+1-1}{%
\isa{{\isasymlbrakk}\isaconst{sri{\isacharunderscore}{\kern0pt}host}\ \isavar{slt}\ \isavar{sR}\ \isavar{E}\ \isavar{ar}\ \isavar{lv}\ \isavar{ante}\ \isavar{X}{\isacharsemicolon}{\kern0pt}\ \isaconst{valid}\ \isavar{P}{\isasymrbrakk}\ {\isasymLongrightarrow}\ \isaconst{prf{\isacharunderscore}{\kern0pt}derives{\isachardot}{\kern0pt}valid}\ {\isacharparenleft}{\kern0pt}\isaconst{sri{\isacharunderscore}{\kern0pt}host{\isachardot}{\kern0pt}sri{\isacharunderscore}{\kern0pt}derives}\ \isavar{E}\ \isavar{ar}\ \isavar{ante}\ \isavar{X}\ \isavar{bnd}{\isacharparenright}{\kern0pt}\ \isavar{P}}%
}%
\SNIP{Hybrids-Paper-Statements:thm:sri-valid-wff+1-0}{%
\isakeywordONE{thm}\isamarkupfalse%
\ sri{\isacharunderscore}{\kern0pt}valid{\isacharunderscore}{\kern0pt}wff%
\isanewline%
}%
\SNIP{Hybrids-Paper-Statements:thm:sri-valid-wff+1-1}{%
\isa{{\isasymlbrakk}\isaconst{sri{\isacharunderscore}{\kern0pt}host}\ \isavar{slt}\ \isavar{sR}\ \isavar{E}\ \isavar{ar}\ \isavar{lv}\ \isavar{ante}\ \isavar{X}{\isacharsemicolon}{\kern0pt}\ \isaconst{prf{\isacharunderscore}{\kern0pt}derives{\isachardot}{\kern0pt}valid}\ {\isacharparenleft}{\kern0pt}\isaconst{sri{\isacharunderscore}{\kern0pt}host{\isachardot}{\kern0pt}sri{\isacharunderscore}{\kern0pt}derives}\ \isavar{E}\ \isavar{ar}\ \isavar{ante}\ \isavar{X}\ \isavar{bnd}{\isacharparenright}{\kern0pt}\ \isavar{P}{\isacharsemicolon}{\kern0pt}\ \isavar{P}\ {\isasymC}{\isasymlbrakk}\isavar{{\isasymGamma}}\ {\isasymturnstile}\ \isavar{c}{\isasymrbrakk}{\isasymrbrakk}\ {\isasymLongrightarrow}\ \isaconst{wftx}\ \isavar{E}\ \isavar{c}}%
}%
\SNIP{Hybrids-Paper-Statements:thm:sri-vcr-imp-vcrs-star+1-0}{%
\isakeywordONE{thm}\isamarkupfalse%
\ sri{\isacharunderscore}{\kern0pt}vcr{\isacharunderscore}{\kern0pt}imp{\isacharunderscore}{\kern0pt}vcrs{\isacharunderscore}{\kern0pt}star%
\isanewline%
}%
\SNIP{Hybrids-Paper-Statements:thm:sri-vcr-imp-vcrs-star+1-1}{%
\isa{{\isasymlbrakk}\isaconst{sri{\isacharunderscore}{\kern0pt}host}\ \isavar{slt}\ \isavar{sR}\ \isavar{E}\ \isavar{ar}\ \isavar{lv}\ \isavar{ante}\ \isavar{X}{\isacharsemicolon}{\kern0pt}\ \isaconst{sri{\isacharunderscore}{\kern0pt}host{\isachardot}{\kern0pt}sri{\isacharunderscore}{\kern0pt}vcrd}\ \isavar{E}\ \isavar{ar}\ \isavar{lv}\ \isavar{ante}\ \isavar{X}\ \isavar{bnd}\ \isavar{L}\ \isavar{Kp}\ \isavar{d}\ \isavar{Xs}\ \isavar{Ys}{\isasymrbrakk}\ {\isasymLongrightarrow}\ {\isacharparenleft}{\kern0pt}\isaconst{sri{\isacharunderscore}{\kern0pt}host{\isachardot}{\kern0pt}sri{\isacharunderscore}{\kern0pt}vcrsd}\ \isavar{E}\ \isavar{ar}\ \isavar{lv}\ \isavar{ante}\ \isavar{X}\ \isavar{bnd}\ \isavar{L}\ \isavar{Kp}\ \isavar{d}{\isacharparenright}{\kern0pt}\isactrlsup {\isacharasterisk}{\kern0pt}\isactrlsup {\isacharasterisk}{\kern0pt}\ \isavar{Xs}\ \isavar{Ys}}%
}%
\SNIP{Hybrids-Paper-Statements:thm:sri-vcr-subf1+1-0}{%
\isakeywordONE{thm}\isamarkupfalse%
\ sri{\isacharunderscore}{\kern0pt}vcr{\isacharunderscore}{\kern0pt}subf{\isadigit{1}}%
\isanewline%
}%
\SNIP{Hybrids-Paper-Statements:thm:sri-vcr-subf1+1-1}{%
\isa{{\isasymlbrakk}\isaconst{sri{\isacharunderscore}{\kern0pt}host}\ \isavar{slt}\ \isavar{sR}\ \isavar{E}\ \isavar{ar}\ \isavar{lv}\ \isavar{ante}\ \isavar{X}{\isacharsemicolon}{\kern0pt}\ {\isasymAnd}\isabound{v}{\isachardot}{\kern0pt}\ \isaconst{sri{\isacharunderscore}{\kern0pt}host{\isachardot}{\kern0pt}sri{\isacharunderscore}{\kern0pt}vcrd}\ \isavar{E}\ \isavar{ar}\ \isavar{lv}\ \isavar{ante}\ \isavar{X}\ \isavar{bnd}\ \isavar{L}\ \isavar{Kp}\ {\isadigit{0}}\ {\isacharparenleft}{\kern0pt}\isavar{{\isasymsigma}}\ \isabound{v}{\isacharparenright}{\kern0pt}\ {\isacharparenleft}{\kern0pt}\isavar{{\isasymsigma}{\isacharprime}{\kern0pt}}\ \isabound{v}{\isacharparenright}{\kern0pt}{\isasymrbrakk}\ {\isasymLongrightarrow}\ \isaconst{sri{\isacharunderscore}{\kern0pt}host{\isachardot}{\kern0pt}sri{\isacharunderscore}{\kern0pt}vcrd}\ \isavar{E}\ \isavar{ar}\ \isavar{lv}\ \isavar{ante}\ \isavar{X}\ \isavar{bnd}\ \isavar{L}\ \isavar{Kp}\ {\isadigit{0}}\ {\isacharparenleft}{\kern0pt}\isavar{{\isasymsigma}}\ {\isasymdownharpoonleft}\ \isavar{p}{\isacharparenright}{\kern0pt}\ {\isacharparenleft}{\kern0pt}\isavar{{\isasymsigma}{\isacharprime}{\kern0pt}}\ {\isasymdownharpoonleft}\ \isavar{p}{\isacharparenright}{\kern0pt}}%
}%
\SNIP{Hybrids-Paper-Statements:thm:sri-vcrd-val+1-0}{%
\isakeywordONE{thm}\isamarkupfalse%
\ sri{\isacharunderscore}{\kern0pt}vcrd{\isacharunderscore}{\kern0pt}val%
\isanewline%
}%
\SNIP{Hybrids-Paper-Statements:thm:sri-vcrd-val+1-1}{%
\isa{{\isasymlbrakk}\isaconst{sri{\isacharunderscore}{\kern0pt}host}\ \isavar{slt}\ \isavar{sR}\ \isavar{E}\ \isavar{ar}\ \isavar{lv}\ \isavar{ante}\ \isavar{X}{\isacharsemicolon}{\kern0pt}\ \isaconst{wftx}\ \isavar{E}\ \isavar{Xs}{\isacharsemicolon}{\kern0pt}\ \isaconst{wftx}\ \isavar{E}\ \isavar{Ys}{\isacharsemicolon}{\kern0pt}\ \isaconst{sri{\isacharunderscore}{\kern0pt}host{\isachardot}{\kern0pt}rko}\ \isavar{E}\ \isavar{ar}\ \isavar{lv}\ \isavar{ante}\ \isavar{X}\ \isavar{bnd}\ \isavar{L}\ \isavar{Kp}\ \isavar{sx}\ \isavar{Xs}\ \isavar{n}{\isacharsemicolon}{\kern0pt}\ \isaconst{sri{\isacharunderscore}{\kern0pt}host{\isachardot}{\kern0pt}rko}\ \isavar{E}\ \isavar{ar}\ \isavar{lv}\ \isavar{ante}\ \isavar{X}\ \isavar{bnd}\ \isavar{L}\ \isavar{Kp}\ \isavar{sy}\ \isavar{Ys}\ \isavar{n}{\isasymrbrakk}\ {\isasymLongrightarrow}\ \isaconst{sri{\isacharunderscore}{\kern0pt}host{\isachardot}{\kern0pt}sri{\isacharunderscore}{\kern0pt}vcrd}\ \isavar{E}\ \isavar{ar}\ \isavar{lv}\ \isavar{ante}\ \isavar{X}\ \isavar{bnd}\ \isavar{L}\ \isavar{Kp}\ \isavar{d}\ {\isacharparenleft}{\kern0pt}\isaconst{trm{\isacharunderscore}{\kern0pt}lift}\ {\isadigit{0}}\ \isavar{d}\ \isavar{Xs}{\isacharparenright}{\kern0pt}\ {\isacharparenleft}{\kern0pt}\isaconst{trm{\isacharunderscore}{\kern0pt}lift}\ {\isadigit{0}}\ \isavar{d}\ \isavar{Ys}{\isacharparenright}{\kern0pt}}%
}%
\SNIP{Hybrids-Paper-Statements:thm:sri-vcrsd-extract+1-0}{%
\isakeywordONE{thm}\isamarkupfalse%
\ sri{\isacharunderscore}{\kern0pt}vcrsd{\isacharunderscore}{\kern0pt}extract%
\isanewline%
}%
\SNIP{Hybrids-Paper-Statements:thm:sri-vcrsd-extract+1-1}{%
\isa{{\isasymlbrakk}\isaconst{sri{\isacharunderscore}{\kern0pt}host}\ \isavar{slt}\ \isavar{sR}\ \isavar{E}\ \isavar{ar}\ \isavar{lv}\ \isavar{ante}\ \isavar{X}{\isacharsemicolon}{\kern0pt}\ \isaconst{sri{\isacharunderscore}{\kern0pt}host{\isachardot}{\kern0pt}sri{\isacharunderscore}{\kern0pt}vcrsd}\ \isavar{E}\ \isavar{ar}\ \isavar{lv}\ \isavar{ante}\ \isavar{X}\ \isavar{bnd}\ \isavar{L}\ \isavar{Kp}\ \isavar{d}\ \isavar{A}\ \isavar{B}{\isacharsemicolon}{\kern0pt}\ \isaconst{fresh}\ \isavar{w}\ \isavar{A}{\isacharsemicolon}{\kern0pt}\ \isaconst{fresh}\ \isavar{w}\ \isavar{B}{\isasymrbrakk}\ {\isasymLongrightarrow}\ {\isasymexists}\isabound{q}\ \isabound{Xs}\ \isabound{Ys}\ \isabound{n}\ \isabound{sx}\ \isabound{sy}{\isachardot}{\kern0pt}\ \isavar{A}\ {\isacharequal}{\kern0pt}\ {\isacharbrackleft}{\kern0pt}\isavar{w}{\isasymZpinj}\isaconst{trm{\isacharunderscore}{\kern0pt}lift}\ {\isadigit{0}}\ \isavar{d}\ \isabound{Xs}{\isacharbrackright}{\kern0pt}\isabound{q}\ {\isasymand}\ \isavar{B}\ {\isacharequal}{\kern0pt}\ {\isacharbrackleft}{\kern0pt}\isavar{w}{\isasymZpinj}\isaconst{trm{\isacharunderscore}{\kern0pt}lift}\ {\isadigit{0}}\ \isavar{d}\ \isabound{Ys}{\isacharbrackright}{\kern0pt}\isabound{q}\ {\isasymand}\ \isaconst{wftx}\ \isavar{E}\ \isabound{Xs}\ {\isasymand}\ \isaconst{wftx}\ \isavar{E}\ \isabound{Ys}\ {\isasymand}\ \isaconst{sri{\isacharunderscore}{\kern0pt}host{\isachardot}{\kern0pt}rko}\ \isavar{E}\ \isavar{ar}\ \isavar{lv}\ \isavar{ante}\ \isavar{X}\ \isavar{bnd}\ \isavar{L}\ \isavar{Kp}\ \isabound{sx}\ \isabound{Xs}\ \isabound{n}\ {\isasymand}\ \isaconst{sri{\isacharunderscore}{\kern0pt}host{\isachardot}{\kern0pt}rko}\ \isavar{E}\ \isavar{ar}\ \isavar{lv}\ \isavar{ante}\ \isavar{X}\ \isavar{bnd}\ \isavar{L}\ \isavar{Kp}\ \isabound{sy}\ \isabound{Ys}\ \isabound{n}\ {\isasymand}\ {\isacharparenleft}{\kern0pt}\isaconst{wftx}\ \isavar{E}\ \isavar{A}\ {\isasymlongrightarrow}\ \isaconst{wftx}\ \isavar{E}\ \isabound{q}{\isacharparenright}{\kern0pt}}%
}%
\SNIP{Hybrids-Paper-Statements:thm:sri-wstrue-NE+1-0}{%
\isakeywordONE{thm}\isamarkupfalse%
\ sri{\isacharunderscore}{\kern0pt}wstrue{\isacharunderscore}{\kern0pt}NE%
\isanewline%
}%
\SNIP{Hybrids-Paper-Statements:thm:sri-wstrue-NE+1-1}{%
\isa{{\isasymlbrakk}\isaconst{sri{\isacharunderscore}{\kern0pt}host}\ \isavar{slt}\ \isavar{sR}\ \isavar{E}\ \isavar{ar}\ \isavar{lv}\ \isavar{ante}\ \isavar{X}{\isacharsemicolon}{\kern0pt}\ \isaconst{sri{\isacharunderscore}{\kern0pt}host{\isachardot}{\kern0pt}sri{\isacharunderscore}{\kern0pt}wstrue}\ \isavar{slt}\ \isavar{E}\ \isavar{ar}\ \isavar{lv}\ \isavar{ante}\ \isavar{X}\ \isavar{bnd}\ \isavar{{\isasymsigma}}\ {\isacharparenleft}{\kern0pt}\isavar{a}\ \isactrlbold N{\isacharparenright}{\kern0pt}{\isacharsemicolon}{\kern0pt}\ {\isasymAnd}\isabound{s}\ \isabound{n}{\isachardot}{\kern0pt}\ \isaconst{sri{\isacharunderscore}{\kern0pt}host{\isachardot}{\kern0pt}rko}\ \isavar{E}\ \isavar{ar}\ \isavar{lv}\ \isavar{ante}\ \isavar{X}\ \isavar{bnd}\ {\isacharparenleft}{\kern0pt}\isaconst{sri{\isacharunderscore}{\kern0pt}host{\isachardot}{\kern0pt}sri{\isacharunderscore}{\kern0pt}L}\ \isavar{slt}\ \isavar{E}\ \isavar{ar}\ \isavar{lv}\ \isavar{ante}\ \isavar{X}\ \isavar{bnd}{\isacharparenright}{\kern0pt}\ {\isacharparenleft}{\kern0pt}{\isasymlambda}{\isacharunderscore}{\kern0pt}{\isachardot}{\kern0pt}\ \isaconst{True}{\isacharparenright}{\kern0pt}\ \isabound{s}\ {\isacharparenleft}{\kern0pt}\isavar{{\isasymsigma}}\ {\isasymdownharpoonleft}\ \isavar{a}{\isacharparenright}{\kern0pt}\ \isabound{n}\ {\isasymLongrightarrow}\ \isavar{thesis}{\isasymrbrakk}\ {\isasymLongrightarrow}\ \isavar{thesis}}%
}%
\SNIP{Hybrids-Paper-Statements:context:sri-tab-re+3-0}{%
\isakeywordONE{context}\isamarkupfalse%
\ sri{\isacharunderscore}{\kern0pt}tab{\isacharunderscore}{\kern0pt}re%
}%
\SNIP{Hybrids-Paper-Statements:thm:anteC-ante+1-0}{%
\isakeywordONE{thm}\isamarkupfalse%
\ anteC{\isacharunderscore}{\kern0pt}ante%
\isanewline%
}%
\SNIP{Hybrids-Paper-Statements:thm:anteC-ante+1-1}{%
\isa{{\isasymlbrakk}\isaconst{sri{\isacharunderscore}{\kern0pt}tab{\isacharunderscore}{\kern0pt}re}\ \isavar{slt}\ \isavar{sR}\ \isavar{E}\ \isavar{ar}\ \isavar{lv}\ \isavar{ante}\ \isavar{arC}\ \isavar{anteC}{\isacharsemicolon}{\kern0pt}\ \isavar{k}\ {\isasymin}\ \isavar{E}{\isacharsemicolon}{\kern0pt}\ \isaconst{length}\ \isavar{ts}\ {\isacharequal}{\kern0pt}\ \isavar{ar}\ \isavar{k}{\isasymrbrakk}\ {\isasymLongrightarrow}\ \isavar{anteC}\ \isavar{k}\ {\isasymlbrace}\isavar{ts}{\isasymrbrace}\ {\isacharequal}{\kern0pt}\ {\isasymlbrace}\isavar{ante}\ \isavar{k}\ \isavar{ts}{\isasymrbrace}}%
}%
\SNIP{Hybrids-Paper-Statements:thm:arC-ar+1-0}{%
\isakeywordONE{thm}\isamarkupfalse%
\ arC{\isacharunderscore}{\kern0pt}ar%
\isanewline%
}%
\SNIP{Hybrids-Paper-Statements:thm:arC-ar+1-1}{%
\isa{{\isasymlbrakk}\isaconst{sri{\isacharunderscore}{\kern0pt}tab{\isacharunderscore}{\kern0pt}re}\ \isavar{slt}\ \isavar{sR}\ \isavar{E}\ \isavar{ar}\ \isavar{lv}\ \isavar{ante}\ \isavar{arC}\ \isavar{anteC}{\isacharsemicolon}{\kern0pt}\ \isavar{k}\ {\isasymin}\ \isavar{E}{\isasymrbrakk}\ {\isasymLongrightarrow}\ \isavar{arC}\ \isavar{k}\ \isavar{y}\ {\isacharequal}{\kern0pt}\ \isavar{ar}\ \isavar{k}}%
}%
\SNIP{Hybrids-Paper-Statements:thm:n2pr-rk-nind+1-0}{%
\isakeywordONE{thm}\isamarkupfalse%
\ n{\isadigit{2}}pr{\isacharunderscore}{\kern0pt}rk{\isacharunderscore}{\kern0pt}nind%
\isanewline%
}%
\SNIP{Hybrids-Paper-Statements:thm:n2pr-rk-nind+1-1}{%
\isa{\isaconst{sri{\isacharunderscore}{\kern0pt}tab{\isacharunderscore}{\kern0pt}re}\ \isavar{slt}\ \isavar{sR}\ \isavar{E}\ \isavar{ar}\ \isavar{lv}\ \isavar{ante}\ \isavar{arC}\ \isavar{anteC}\ {\isasymLongrightarrow}\ \isaconst{n{\isadigit{2}}pr}\ {\isacharparenleft}{\kern0pt}{\isasymlambda}\isabound{x}\ \isabound{y}{\isachardot}{\kern0pt}\ {\isasymlbrace}\isaconst{try{\isacharunderscore}{\kern0pt}rule}\ {\isacharparenleft}{\kern0pt}\isaconst{sri{\isacharunderscore}{\kern0pt}tab{\isachardot}{\kern0pt}sri{\isacharunderscore}{\kern0pt}nind}\ \isavar{E}{\isacharparenright}{\kern0pt}\ \isabound{x}\ \isabound{y}{\isasymrbrace}{\isacharparenright}{\kern0pt}}%
}%
\SNIP{Hybrids-Paper-Statements:thm:n2pr-rk-wrows+1-0}{%
\isakeywordONE{thm}\isamarkupfalse%
\ n{\isadigit{2}}pr{\isacharunderscore}{\kern0pt}rk{\isacharunderscore}{\kern0pt}wrows%
\isanewline%
}%
\SNIP{Hybrids-Paper-Statements:thm:n2pr-rk-wrows+1-1}{%
\isa{\isaconst{sri{\isacharunderscore}{\kern0pt}tab{\isacharunderscore}{\kern0pt}re}\ \isavar{slt}\ \isavar{sR}\ \isavar{E}\ \isavar{ar}\ \isavar{lv}\ \isavar{ante}\ \isavar{arC}\ \isavar{anteC}\ {\isasymLongrightarrow}\ \isaconst{n{\isadigit{2}}pr}\ {\isacharparenleft}{\kern0pt}{\isasymlambda}\isabound{x}\ \isabound{y}{\isachardot}{\kern0pt}\ {\isasymlbrace}\isaconst{try{\isacharunderscore}{\kern0pt}rule}\ {\isacharparenleft}{\kern0pt}\isaconst{sri{\isacharunderscore}{\kern0pt}tab{\isachardot}{\kern0pt}sri{\isacharunderscore}{\kern0pt}wrows}\ \isavar{E}{\isacharparenright}{\kern0pt}\ \isabound{x}\ \isabound{y}{\isasymrbrace}{\isacharparenright}{\kern0pt}}%
}%
\SNIP{Hybrids-Paper-Statements:thm:n2pr-rkd-E+1-0}{%
\isakeywordONE{thm}\isamarkupfalse%
\ n{\isadigit{2}}pr{\isacharunderscore}{\kern0pt}rkd{\isacharunderscore}{\kern0pt}E%
\isanewline%
}%
\SNIP{Hybrids-Paper-Statements:thm:n2pr-rkd-E+1-1}{%
\isa{\isaconst{sri{\isacharunderscore}{\kern0pt}tab{\isacharunderscore}{\kern0pt}re}\ \isavar{slt}\ \isavar{sR}\ \isavar{E}\ \isavar{ar}\ \isavar{lv}\ \isavar{ante}\ \isavar{arC}\ \isavar{anteC}\ {\isasymLongrightarrow}\ \isaconst{n{\isadigit{2}}pr}\ {\isacharparenleft}{\kern0pt}{\isasymlambda}\isabound{x}\ \isabound{y}{\isachardot}{\kern0pt}\ {\isasymlbrace}\isaconst{try{\isacharunderscore}{\kern0pt}rule}\ {\isacharparenleft}{\kern0pt}\isaconst{sri{\isacharunderscore}{\kern0pt}tab{\isacharunderscore}{\kern0pt}re{\isachardot}{\kern0pt}rkd{\isacharunderscore}{\kern0pt}E}\ \isavar{E}\ \isavar{arC}\ \isavar{anteC}{\isacharparenright}{\kern0pt}\ \isabound{x}\ \isabound{y}{\isasymrbrace}{\isacharparenright}{\kern0pt}}%
}%
\SNIP{Hybrids-Paper-Statements:thm:n2pr-rkd-I+1-0}{%
\isakeywordONE{thm}\isamarkupfalse%
\ n{\isadigit{2}}pr{\isacharunderscore}{\kern0pt}rkd{\isacharunderscore}{\kern0pt}I%
\isanewline%
}%
\SNIP{Hybrids-Paper-Statements:thm:n2pr-rkd-I+1-1}{%
\isa{\isaconst{sri{\isacharunderscore}{\kern0pt}tab{\isacharunderscore}{\kern0pt}re}\ \isavar{slt}\ \isavar{sR}\ \isavar{E}\ \isavar{ar}\ \isavar{lv}\ \isavar{ante}\ \isavar{arC}\ \isavar{anteC}\ {\isasymLongrightarrow}\ \isaconst{n{\isadigit{2}}pr}\ {\isacharparenleft}{\kern0pt}{\isasymlambda}\isabound{x}\ \isabound{y}{\isachardot}{\kern0pt}\ {\isasymlbrace}\isaconst{try{\isacharunderscore}{\kern0pt}rule}\ {\isacharparenleft}{\kern0pt}\isaconst{sri{\isacharunderscore}{\kern0pt}tab{\isacharunderscore}{\kern0pt}re{\isachardot}{\kern0pt}rkd{\isacharunderscore}{\kern0pt}I}\ \isavar{E}\ \isavar{arC}\ \isavar{anteC}{\isacharparenright}{\kern0pt}\ \isabound{x}\ \isabound{y}{\isasymrbrace}{\isacharparenright}{\kern0pt}}%
}%
\SNIP{Hybrids-Paper-Statements:thm:pr-anteC+1-0}{%
\isakeywordONE{thm}\isamarkupfalse%
\ pr{\isacharunderscore}{\kern0pt}anteC%
\isanewline%
}%
\SNIP{Hybrids-Paper-Statements:thm:pr-anteC+1-1}{%
\isa{\isaconst{sri{\isacharunderscore}{\kern0pt}tab{\isacharunderscore}{\kern0pt}re}\ \isavar{slt}\ \isavar{sR}\ \isavar{E}\ \isavar{ar}\ \isavar{lv}\ \isavar{ante}\ \isavar{arC}\ \isavar{anteC}\ {\isasymLongrightarrow}\ \isaconst{n{\isadigit{2}}pr}\ \isavar{anteC}}%
}%
\SNIP{Hybrids-Paper-Statements:thm:pr-arC+1-0}{%
\isakeywordONE{thm}\isamarkupfalse%
\ pr{\isacharunderscore}{\kern0pt}arC%
\isanewline%
}%
\SNIP{Hybrids-Paper-Statements:thm:pr-arC+1-1}{%
\isa{\isaconst{sri{\isacharunderscore}{\kern0pt}tab{\isacharunderscore}{\kern0pt}re}\ \isavar{slt}\ \isavar{sR}\ \isavar{E}\ \isavar{ar}\ \isavar{lv}\ \isavar{ante}\ \isavar{arC}\ \isavar{anteC}\ {\isasymLongrightarrow}\ \isaconst{n{\isadigit{2}}pr}\ \isavar{arC}}%
}%
\SNIP{Hybrids-Paper-Statements:thm:pr-mem+1-0}{%
\isakeywordONE{thm}\isamarkupfalse%
\ pr{\isacharunderscore}{\kern0pt}mem%
\isanewline%
}%
\SNIP{Hybrids-Paper-Statements:thm:pr-mem+1-1}{%
\isa{\isaconst{sri{\isacharunderscore}{\kern0pt}tab{\isacharunderscore}{\kern0pt}re}\ \isavar{slt}\ \isavar{sR}\ \isavar{E}\ \isavar{ar}\ \isavar{lv}\ \isavar{ante}\ \isavar{arC}\ \isavar{anteC}\ {\isasymLongrightarrow}\ \isaconst{n{\isadigit{2}}pr}\ {\isacharparenleft}{\kern0pt}{\isasymlambda}\isabound{x}\ \isabound{y}{\isachardot}{\kern0pt}\ {\isasymlbrace}\isabound{x}\ {\isasymin}\ \isavar{E}{\isasymrbrace}{\isacharparenright}{\kern0pt}}%
}%
\SNIP{Hybrids-Paper-Statements:thm:rkd-E-iff+1-0}{%
\isakeywordONE{thm}\isamarkupfalse%
\ rkd{\isacharunderscore}{\kern0pt}E{\isacharunderscore}{\kern0pt}iff%
\isanewline%
}%
\SNIP{Hybrids-Paper-Statements:thm:rkd-E-iff+1-1}{%
\isa{\isaconst{sri{\isacharunderscore}{\kern0pt}tab{\isacharunderscore}{\kern0pt}re}\ \isavar{slt}\ \isavar{sR}\ \isavar{E}\ \isavar{ar}\ \isavar{lv}\ \isavar{ante}\ \isavar{arC}\ \isavar{anteC}\ {\isasymLongrightarrow}\ \isaconst{sri{\isacharunderscore}{\kern0pt}tab{\isacharunderscore}{\kern0pt}re{\isachardot}{\kern0pt}rkd{\isacharunderscore}{\kern0pt}E}\ \isavar{E}\ \isavar{arC}\ \isavar{anteC}\ \isavar{P}\ \isavar{{\isasymGamma}}\ \isavar{c}\ {\isacharequal}{\kern0pt}\ \isaconst{sri{\isacharunderscore}{\kern0pt}tab{\isachardot}{\kern0pt}sri{\isacharunderscore}{\kern0pt}E}\ \isavar{E}\ \isavar{ar}\ \isavar{ante}\ \isavar{P}\ \isavar{{\isasymGamma}}\ \isavar{c}}%
}%
\SNIP{Hybrids-Paper-Statements:thm:rkd-I-iff+1-0}{%
\isakeywordONE{thm}\isamarkupfalse%
\ rkd{\isacharunderscore}{\kern0pt}I{\isacharunderscore}{\kern0pt}iff%
\isanewline%
}%
\SNIP{Hybrids-Paper-Statements:thm:rkd-I-iff+1-1}{%
\isa{\isaconst{sri{\isacharunderscore}{\kern0pt}tab{\isacharunderscore}{\kern0pt}re}\ \isavar{slt}\ \isavar{sR}\ \isavar{E}\ \isavar{ar}\ \isavar{lv}\ \isavar{ante}\ \isavar{arC}\ \isavar{anteC}\ {\isasymLongrightarrow}\ \isaconst{sri{\isacharunderscore}{\kern0pt}tab{\isacharunderscore}{\kern0pt}re{\isachardot}{\kern0pt}rkd{\isacharunderscore}{\kern0pt}I}\ \isavar{E}\ \isavar{arC}\ \isavar{anteC}\ \isavar{P}\ \isavar{{\isasymGamma}}\ \isavar{c}\ {\isacharequal}{\kern0pt}\ \isaconst{sri{\isacharunderscore}{\kern0pt}tab{\isachardot}{\kern0pt}sri{\isacharunderscore}{\kern0pt}I}\ \isavar{E}\ \isavar{ar}\ \isavar{ante}\ \isavar{P}\ \isavar{{\isasymGamma}}\ \isavar{c}}%
}%
\SNIP{Hybrids-Paper-Statements:thm:rkr-C-eq+1-0}{%
\isakeywordONE{thm}\isamarkupfalse%
\ rkr{\isacharunderscore}{\kern0pt}C{\isacharunderscore}{\kern0pt}eq%
\isanewline%
}%
\SNIP{Hybrids-Paper-Statements:thm:rkr-C-eq+1-1}{%
\isa{{\isasymlbrakk}\isaconst{sri{\isacharunderscore}{\kern0pt}tab{\isacharunderscore}{\kern0pt}re}\ \isavar{slt}\ \isavar{sR}\ \isavar{E}\ \isavar{ar}\ \isavar{lv}\ \isavar{ante}\ \isavar{arC}\ \isavar{anteC}{\isacharsemicolon}{\kern0pt}\ \isaconst{sri{\isacharunderscore}{\kern0pt}tab{\isachardot}{\kern0pt}rkr{\isacharunderscore}{\kern0pt}isF}\ \isavar{E}\ \isavar{ar}\ \isavar{t}{\isasymrbrakk}\ {\isasymLongrightarrow}\ \isaconst{take}\ {\isacharparenleft}{\kern0pt}\isavar{arC}\ {\isacharparenleft}{\kern0pt}\isaconst{rkr{\isacharunderscore}{\kern0pt}op}\ {\isacharparenleft}{\kern0pt}\isaconst{fst}\ {\isacharparenleft}{\kern0pt}\isaconst{rkr{\isacharunderscore}{\kern0pt}sp}\ \isavar{t}{\isacharparenright}{\kern0pt}{\isacharparenright}{\kern0pt}{\isacharparenright}{\kern0pt}\ {\isadigit{0}}{\isacharparenright}{\kern0pt}\ {\isacharparenleft}{\kern0pt}\isaconst{snd}\ {\isacharparenleft}{\kern0pt}\isaconst{rkr{\isacharunderscore}{\kern0pt}sp}\ \isavar{t}{\isacharparenright}{\kern0pt}{\isacharparenright}{\kern0pt}\ {\isacharequal}{\kern0pt}\ \isaconst{take}\ {\isacharparenleft}{\kern0pt}\isavar{ar}\ {\isacharparenleft}{\kern0pt}\isaconst{rkr{\isacharunderscore}{\kern0pt}op}\ {\isacharparenleft}{\kern0pt}\isaconst{fst}\ {\isacharparenleft}{\kern0pt}\isaconst{rkr{\isacharunderscore}{\kern0pt}sp}\ \isavar{t}{\isacharparenright}{\kern0pt}{\isacharparenright}{\kern0pt}{\isacharparenright}{\kern0pt}{\isacharparenright}{\kern0pt}\ {\isacharparenleft}{\kern0pt}\isaconst{snd}\ {\isacharparenleft}{\kern0pt}\isaconst{rkr{\isacharunderscore}{\kern0pt}sp}\ \isavar{t}{\isacharparenright}{\kern0pt}{\isacharparenright}{\kern0pt}\isasep\isanewline%
}%
\SNIP{Hybrids-Paper-Statements:thm:rkr-C-eq+1-2}{%
{\isasymlbrakk}\isaconst{sri{\isacharunderscore}{\kern0pt}tab{\isacharunderscore}{\kern0pt}re}\ \isavar{slt}\ \isavar{sR}\ \isavar{E}\ \isavar{ar}\ \isavar{lv}\ \isavar{ante}\ \isavar{arC}\ \isavar{anteC}{\isacharsemicolon}{\kern0pt}\ \isaconst{sri{\isacharunderscore}{\kern0pt}tab{\isachardot}{\kern0pt}rkr{\isacharunderscore}{\kern0pt}isF}\ \isavar{E}\ \isavar{ar}\ \isavar{t}{\isasymrbrakk}\ {\isasymLongrightarrow}\ \isaconst{nthu}\ {\isacharparenleft}{\kern0pt}\isaconst{snd}\ {\isacharparenleft}{\kern0pt}\isaconst{rkr{\isacharunderscore}{\kern0pt}sp}\ \isavar{t}{\isacharparenright}{\kern0pt}{\isacharparenright}{\kern0pt}\ {\isacharparenleft}{\kern0pt}\isavar{arC}\ {\isacharparenleft}{\kern0pt}\isaconst{rkr{\isacharunderscore}{\kern0pt}op}\ {\isacharparenleft}{\kern0pt}\isaconst{fst}\ {\isacharparenleft}{\kern0pt}\isaconst{rkr{\isacharunderscore}{\kern0pt}sp}\ \isavar{t}{\isacharparenright}{\kern0pt}{\isacharparenright}{\kern0pt}{\isacharparenright}{\kern0pt}\ {\isadigit{0}}{\isacharparenright}{\kern0pt}\ {\isacharequal}{\kern0pt}\ \isaconst{nthu}\ {\isacharparenleft}{\kern0pt}\isaconst{snd}\ {\isacharparenleft}{\kern0pt}\isaconst{rkr{\isacharunderscore}{\kern0pt}sp}\ \isavar{t}{\isacharparenright}{\kern0pt}{\isacharparenright}{\kern0pt}\ {\isacharparenleft}{\kern0pt}\isavar{ar}\ {\isacharparenleft}{\kern0pt}\isaconst{rkr{\isacharunderscore}{\kern0pt}op}\ {\isacharparenleft}{\kern0pt}\isaconst{fst}\ {\isacharparenleft}{\kern0pt}\isaconst{rkr{\isacharunderscore}{\kern0pt}sp}\ \isavar{t}{\isacharparenright}{\kern0pt}{\isacharparenright}{\kern0pt}{\isacharparenright}{\kern0pt}{\isacharparenright}{\kern0pt}\isasep\isanewline%
}%
\SNIP{Hybrids-Paper-Statements:thm:rkr-C-eq+1-3}{%
{\isasymlbrakk}\isaconst{sri{\isacharunderscore}{\kern0pt}tab{\isacharunderscore}{\kern0pt}re}\ \isavar{slt}\ \isavar{sR}\ \isavar{E}\ \isavar{ar}\ \isavar{lv}\ \isavar{ante}\ \isavar{arC}\ \isavar{anteC}{\isacharsemicolon}{\kern0pt}\ \isaconst{sri{\isacharunderscore}{\kern0pt}tab{\isachardot}{\kern0pt}rkr{\isacharunderscore}{\kern0pt}isF}\ \isavar{E}\ \isavar{ar}\ \isavar{t}{\isasymrbrakk}\ {\isasymLongrightarrow}\ \isaconst{decode}\ {\isacharparenleft}{\kern0pt}\isavar{anteC}\ {\isacharparenleft}{\kern0pt}\isaconst{rkr{\isacharunderscore}{\kern0pt}op}\ {\isacharparenleft}{\kern0pt}\isaconst{fst}\ {\isacharparenleft}{\kern0pt}\isaconst{rkr{\isacharunderscore}{\kern0pt}sp}\ \isavar{t}{\isacharparenright}{\kern0pt}{\isacharparenright}{\kern0pt}{\isacharparenright}{\kern0pt}\ {\isasymlbrace}\isaconst{take}\ {\isacharparenleft}{\kern0pt}\isavar{ar}\ {\isacharparenleft}{\kern0pt}\isaconst{rkr{\isacharunderscore}{\kern0pt}op}\ {\isacharparenleft}{\kern0pt}\isaconst{fst}\ {\isacharparenleft}{\kern0pt}\isaconst{rkr{\isacharunderscore}{\kern0pt}sp}\ \isavar{t}{\isacharparenright}{\kern0pt}{\isacharparenright}{\kern0pt}{\isacharparenright}{\kern0pt}{\isacharparenright}{\kern0pt}\ {\isacharparenleft}{\kern0pt}\isaconst{snd}\ {\isacharparenleft}{\kern0pt}\isaconst{rkr{\isacharunderscore}{\kern0pt}sp}\ \isavar{t}{\isacharparenright}{\kern0pt}{\isacharparenright}{\kern0pt}{\isasymrbrace}{\isacharparenright}{\kern0pt}\ {\isacharequal}{\kern0pt}\ \isavar{ante}\ {\isacharparenleft}{\kern0pt}\isaconst{rkr{\isacharunderscore}{\kern0pt}op}\ {\isacharparenleft}{\kern0pt}\isaconst{fst}\ {\isacharparenleft}{\kern0pt}\isaconst{rkr{\isacharunderscore}{\kern0pt}sp}\ \isavar{t}{\isacharparenright}{\kern0pt}{\isacharparenright}{\kern0pt}{\isacharparenright}{\kern0pt}\ {\isacharparenleft}{\kern0pt}\isaconst{take}\ {\isacharparenleft}{\kern0pt}\isavar{ar}\ {\isacharparenleft}{\kern0pt}\isaconst{rkr{\isacharunderscore}{\kern0pt}op}\ {\isacharparenleft}{\kern0pt}\isaconst{fst}\ {\isacharparenleft}{\kern0pt}\isaconst{rkr{\isacharunderscore}{\kern0pt}sp}\ \isavar{t}{\isacharparenright}{\kern0pt}{\isacharparenright}{\kern0pt}{\isacharparenright}{\kern0pt}{\isacharparenright}{\kern0pt}\ {\isacharparenleft}{\kern0pt}\isaconst{snd}\ {\isacharparenleft}{\kern0pt}\isaconst{rkr{\isacharunderscore}{\kern0pt}sp}\ \isavar{t}{\isacharparenright}{\kern0pt}{\isacharparenright}{\kern0pt}{\isacharparenright}{\kern0pt}}%
}%
\SNIP{Hybrids-Paper-Statements:thm:rkr-der-iff+1-0}{%
\isakeywordONE{thm}\isamarkupfalse%
\ rkr{\isacharunderscore}{\kern0pt}der{\isacharunderscore}{\kern0pt}iff%
\isanewline%
}%
\SNIP{Hybrids-Paper-Statements:thm:rkr-der-iff+1-1}{%
\isa{\isaconst{sri{\isacharunderscore}{\kern0pt}tab{\isacharunderscore}{\kern0pt}re}\ \isavar{slt}\ \isavar{sR}\ \isavar{E}\ \isavar{ar}\ \isavar{lv}\ \isavar{ante}\ \isavar{arC}\ \isavar{anteC}\ {\isasymLongrightarrow}\ \isaconst{sri{\isacharunderscore}{\kern0pt}host{\isachardot}{\kern0pt}sri{\isacharunderscore}{\kern0pt}derives}\ \isavar{E}\ \isavar{ar}\ \isavar{ante}\ \isaconst{sri{\isacharunderscore}{\kern0pt}noX}\ {\isacharparenleft}{\kern0pt}{\isasymlambda}{\isacharunderscore}{\kern0pt}\ {\isacharunderscore}{\kern0pt}{\isachardot}{\kern0pt}\ {\isacharbrackleft}{\kern0pt}{\isacharbrackright}{\kern0pt}{\isacharparenright}{\kern0pt}\ \isavar{P}\ \isavar{{\isasymGamma}}\ \isavar{c}\ {\isacharequal}{\kern0pt}\ {\isacharparenleft}{\kern0pt}\isavar{P}\ {\isasymD}{\isasymlbrakk}\isavar{{\isasymGamma}}\ {\isasymturnstile}\ \isavar{c}{\isasymrbrakk}\ {\isasymor}\ \isaconst{sri{\isacharunderscore}{\kern0pt}tab{\isachardot}{\kern0pt}sri{\isacharunderscore}{\kern0pt}wrows}\ \isavar{E}\ \isavar{P}\ \isavar{{\isasymGamma}}\ \isavar{c}\ {\isasymor}\ \isaconst{sri{\isacharunderscore}{\kern0pt}tab{\isachardot}{\kern0pt}sri{\isacharunderscore}{\kern0pt}nind}\ \isavar{E}\ \isavar{P}\ \isavar{{\isasymGamma}}\ \isavar{c}\ {\isasymor}\ \isaconst{sri{\isacharunderscore}{\kern0pt}tab{\isachardot}{\kern0pt}sri{\isacharunderscore}{\kern0pt}I}\ \isavar{E}\ \isavar{ar}\ \isavar{ante}\ \isavar{P}\ \isavar{{\isasymGamma}}\ \isavar{c}\ {\isasymor}\ \isaconst{sri{\isacharunderscore}{\kern0pt}tab{\isachardot}{\kern0pt}sri{\isacharunderscore}{\kern0pt}E}\ \isavar{E}\ \isavar{ar}\ \isavar{ante}\ \isavar{P}\ \isavar{{\isasymGamma}}\ \isavar{c}\ {\isasymor}\ \isaconst{sri{\isacharunderscore}{\kern0pt}noX}\ \isavar{P}\ \isavar{{\isasymGamma}}\ \isavar{c}{\isacharparenright}{\kern0pt}}%
}%
\SNIP{Hybrids-Paper-Statements:thm:rkr-der-pr+1-0}{%
\isakeywordONE{thm}\isamarkupfalse%
\ rkr{\isacharunderscore}{\kern0pt}der{\isacharunderscore}{\kern0pt}pr%
\isanewline%
}%
\SNIP{Hybrids-Paper-Statements:thm:rkr-der-pr+1-1}{%
\isa{{\isasymlbrakk}\isaconst{sri{\isacharunderscore}{\kern0pt}tab{\isacharunderscore}{\kern0pt}re}\ \isavar{slt}\ \isavar{sR}\ \isavar{E}\ \isavar{ar}\ \isavar{lv}\ \isavar{ante}\ \isavar{arC}\ \isavar{anteC}{\isacharsemicolon}{\kern0pt}\ \isaconst{n{\isadigit{2}}pr}\ {\isacharparenleft}{\kern0pt}{\isasymlambda}\isabound{x}\ \isabound{y}{\isachardot}{\kern0pt}\ {\isasymlbrace}\isavar{P}\ \isabound{x}\ \isabound{y}{\isasymrbrace}{\isacharparenright}{\kern0pt}{\isacharsemicolon}{\kern0pt}\ \isaconst{n{\isadigit{2}}pr}\ {\isacharparenleft}{\kern0pt}{\isasymlambda}\isabound{x}\ \isabound{y}{\isachardot}{\kern0pt}\ {\isasymlbrace}\isavar{H}\ \isabound{x}\ \isabound{y}{\isasymrbrace}{\isacharparenright}{\kern0pt}{\isacharsemicolon}{\kern0pt}\ \isaconst{n{\isadigit{2}}pr}\ {\isacharparenleft}{\kern0pt}{\isasymlambda}\isabound{x}\ \isabound{y}{\isachardot}{\kern0pt}\ {\isasymlbrace}\isavar{c}\ \isabound{x}\ \isabound{y}{\isasymrbrace}{\isacharparenright}{\kern0pt}{\isasymrbrakk}\ {\isasymLongrightarrow}\ \isaconst{n{\isadigit{2}}pr}\ {\isacharparenleft}{\kern0pt}{\isasymlambda}\isabound{x}\ \isabound{y}{\isachardot}{\kern0pt}\ {\isasymlbrace}\isaconst{sri{\isacharunderscore}{\kern0pt}host{\isachardot}{\kern0pt}sri{\isacharunderscore}{\kern0pt}derives}\ \isavar{E}\ \isavar{ar}\ \isavar{ante}\ \isaconst{sri{\isacharunderscore}{\kern0pt}noX}\ {\isacharparenleft}{\kern0pt}{\isasymlambda}{\isacharunderscore}{\kern0pt}\ {\isacharunderscore}{\kern0pt}{\isachardot}{\kern0pt}\ {\isacharbrackleft}{\kern0pt}{\isacharbrackright}{\kern0pt}{\isacharparenright}{\kern0pt}\ {\isacharparenleft}{\kern0pt}\isavar{P}\ \isabound{x}\ \isabound{y}{\isacharparenright}{\kern0pt}\ {\isacharparenleft}{\kern0pt}\isavar{H}\ \isabound{x}\ \isabound{y}{\isacharparenright}{\kern0pt}\ {\isacharparenleft}{\kern0pt}\isavar{c}\ \isabound{x}\ \isabound{y}{\isacharparenright}{\kern0pt}{\isasymrbrace}{\isacharparenright}{\kern0pt}}%
}%
\SNIP{Hybrids-Paper-Statements:thm:rkr-host+1-0}{%
\isakeywordONE{thm}\isamarkupfalse%
\ rkr{\isacharunderscore}{\kern0pt}host%
\isanewline%
}%
\SNIP{Hybrids-Paper-Statements:thm:rkr-host+1-1}{%
\isa{\isaconst{sri{\isacharunderscore}{\kern0pt}tab{\isacharunderscore}{\kern0pt}re}\ \isavar{slt}\ \isavar{sR}\ \isavar{E}\ \isavar{ar}\ \isavar{lv}\ \isavar{ante}\ \isavar{arC}\ \isavar{anteC}\ {\isasymLongrightarrow}\ \isaconst{sri{\isacharunderscore}{\kern0pt}host}\ \isavar{slt}\ \isavar{sR}\ \isavar{E}\ \isavar{ar}\ \isavar{lv}\ \isavar{ante}\ \isaconst{sri{\isacharunderscore}{\kern0pt}noX}}%
}%
\SNIP{Hybrids-Paper-Statements:thm:rkr-ouniv-re+1-0}{%
\isakeywordONE{thm}\isamarkupfalse%
\ rkr{\isacharunderscore}{\kern0pt}ouniv{\isacharunderscore}{\kern0pt}re%
\isanewline%
}%
\SNIP{Hybrids-Paper-Statements:thm:rkr-ouniv-re+1-1}{%
\isa{\isaconst{sri{\isacharunderscore}{\kern0pt}tab{\isacharunderscore}{\kern0pt}re}\ \isavar{slt}\ \isavar{sR}\ \isavar{E}\ \isavar{ar}\ \isavar{lv}\ \isavar{ante}\ \isavar{arC}\ \isavar{anteC}\ {\isasymLongrightarrow}\ \isaconst{renp}\ {\isacharparenleft}{\kern0pt}{\isasymlambda}\isabound{x}{\isachardot}{\kern0pt}\ \isaconst{prf{\isacharunderscore}{\kern0pt}derives{\isachardot}{\kern0pt}entails}\ {\isacharparenleft}{\kern0pt}\isaconst{sri{\isacharunderscore}{\kern0pt}host{\isachardot}{\kern0pt}sri{\isacharunderscore}{\kern0pt}derives}\ \isavar{E}\ \isavar{ar}\ \isavar{ante}\ \isaconst{sri{\isacharunderscore}{\kern0pt}noX}\ {\isacharparenleft}{\kern0pt}{\isasymlambda}{\isacharunderscore}{\kern0pt}\ {\isacharunderscore}{\kern0pt}{\isachardot}{\kern0pt}\ {\isacharbrackleft}{\kern0pt}{\isacharbrackright}{\kern0pt}{\isacharparenright}{\kern0pt}{\isacharparenright}{\kern0pt}\ {\isasymemptyset}\ {\isacharparenleft}{\kern0pt}\isaconst{ouniv}\ \isabound{x}{\isacharparenright}{\kern0pt}{\isacharparenright}{\kern0pt}}%
}%
\SNIP{Hybrids-Paper-Statements:thm:rkr-sfPfJ-n2pr+1-0}{%
\isakeywordONE{thm}\isamarkupfalse%
\ rkr{\isacharunderscore}{\kern0pt}sfPfJ{\isacharunderscore}{\kern0pt}n{\isadigit{2}}pr%
\isanewline%
}%
\SNIP{Hybrids-Paper-Statements:thm:rkr-sfPfJ-n2pr+1-1}{%
\isa{\isaconst{sri{\isacharunderscore}{\kern0pt}tab{\isacharunderscore}{\kern0pt}re}\ \isavar{slt}\ \isavar{sR}\ \isavar{E}\ \isavar{ar}\ \isavar{lv}\ \isavar{ante}\ \isavar{arC}\ \isavar{anteC}\ {\isasymLongrightarrow}\ \isaconst{n{\isadigit{2}}pr}\ {\isacharparenleft}{\kern0pt}\isaconst{sri{\isacharunderscore}{\kern0pt}tab{\isacharunderscore}{\kern0pt}re{\isachardot}{\kern0pt}rkr{\isacharunderscore}{\kern0pt}sfPfJ}\ \isavar{E}\ \isavar{ar}\ \isavar{ante}{\isacharparenright}{\kern0pt}}%
}%
\SNIP{Hybrids-Paper-Statements:thm:rkr-sfdomp+1-0}{%
\isakeywordONE{thm}\isamarkupfalse%
\ rkr{\isacharunderscore}{\kern0pt}sfdomp%
\isanewline%
}%
\SNIP{Hybrids-Paper-Statements:thm:rkr-sfdomp+1-1}{%
\isa{\isaconst{sri{\isacharunderscore}{\kern0pt}tab{\isacharunderscore}{\kern0pt}re}\ \isavar{slt}\ \isavar{sR}\ \isavar{E}\ \isavar{ar}\ \isavar{lv}\ \isavar{ante}\ \isavar{arC}\ \isavar{anteC}\ {\isasymLongrightarrow}\ \isaconst{sfdomp}\ {\isacharparenleft}{\kern0pt}\isaconst{sri{\isacharunderscore}{\kern0pt}tab{\isacharunderscore}{\kern0pt}re{\isachardot}{\kern0pt}rkr{\isacharunderscore}{\kern0pt}sfPfJ}\ \isavar{E}\ \isavar{ar}\ \isavar{ante}{\isacharparenright}{\kern0pt}\ \isavar{z}\ {\isacharequal}{\kern0pt}\ \isaconst{prf{\isacharunderscore}{\kern0pt}derives{\isachardot}{\kern0pt}entails}\ {\isacharparenleft}{\kern0pt}\isaconst{sri{\isacharunderscore}{\kern0pt}host{\isachardot}{\kern0pt}sri{\isacharunderscore}{\kern0pt}derives}\ \isavar{E}\ \isavar{ar}\ \isavar{ante}\ \isaconst{sri{\isacharunderscore}{\kern0pt}noX}\ {\isacharparenleft}{\kern0pt}{\isasymlambda}{\isacharunderscore}{\kern0pt}\ {\isacharunderscore}{\kern0pt}{\isachardot}{\kern0pt}\ {\isacharbrackleft}{\kern0pt}{\isacharbrackright}{\kern0pt}{\isacharparenright}{\kern0pt}{\isacharparenright}{\kern0pt}\ {\isacharparenleft}{\kern0pt}\isaconst{decode}\ {\isacharparenleft}{\kern0pt}\isaconst{cpx}\ \isavar{z}{\isacharparenright}{\kern0pt}{\isacharparenright}{\kern0pt}\ {\isacharparenleft}{\kern0pt}\isaconst{decode}\ {\isacharparenleft}{\kern0pt}\isaconst{cpy}\ \isavar{z}{\isacharparenright}{\kern0pt}{\isacharparenright}{\kern0pt}}%
}%
\SNIP{Hybrids-Paper-Statements:thm:sri-nind-iff+1-0}{%
\isakeywordONE{thm}\isamarkupfalse%
\ sri{\isacharunderscore}{\kern0pt}nind{\isacharunderscore}{\kern0pt}iff%
\isanewline%
}%
\SNIP{Hybrids-Paper-Statements:thm:sri-nind-iff+1-1}{%
\isa{\isaconst{sri{\isacharunderscore}{\kern0pt}tab{\isacharunderscore}{\kern0pt}re}\ \isavar{slt}\ \isavar{sR}\ \isavar{E}\ \isavar{ar}\ \isavar{lv}\ \isavar{ante}\ \isavar{arC}\ \isavar{anteC}\ {\isasymLongrightarrow}\ \isaconst{sri{\isacharunderscore}{\kern0pt}tab{\isachardot}{\kern0pt}sri{\isacharunderscore}{\kern0pt}nind}\ \isavar{E}\ \isavar{P}\ \isavar{{\isasymGamma}}\ \isavar{cc}\ {\isacharequal}{\kern0pt}\ \isaconst{sri{\isacharunderscore}{\kern0pt}tab{\isacharunderscore}{\kern0pt}re{\isachardot}{\kern0pt}rkc{\isacharunderscore}{\kern0pt}ir{\isacharunderscore}{\kern0pt}nat{\isacharunderscore}{\kern0pt}ind{\isacharunderscore}{\kern0pt}sig}\ \isavar{E}\ \isavar{P}\ \isavar{{\isasymGamma}}\ \isavar{cc}}%
}%
\SNIP{Hybrids-Paper-Statements:thm:sri-wrows-iff+1-0}{%
\isakeywordONE{thm}\isamarkupfalse%
\ sri{\isacharunderscore}{\kern0pt}wrows{\isacharunderscore}{\kern0pt}iff%
\isanewline%
}%
\SNIP{Hybrids-Paper-Statements:thm:sri-wrows-iff+1-1}{%
\isa{\isaconst{sri{\isacharunderscore}{\kern0pt}tab{\isacharunderscore}{\kern0pt}re}\ \isavar{slt}\ \isavar{sR}\ \isavar{E}\ \isavar{ar}\ \isavar{lv}\ \isavar{ante}\ \isavar{arC}\ \isavar{anteC}\ {\isasymLongrightarrow}\ \isaconst{sri{\isacharunderscore}{\kern0pt}tab{\isachardot}{\kern0pt}sri{\isacharunderscore}{\kern0pt}wrows}\ \isavar{E}\ \isavar{P}\ \isavar{{\isasymGamma}}\ \isavar{cc}\ {\isacharequal}{\kern0pt}\ {\isacharparenleft}{\kern0pt}\isaconst{sri{\isacharunderscore}{\kern0pt}tab{\isacharunderscore}{\kern0pt}re{\isachardot}{\kern0pt}rkc{\isacharunderscore}{\kern0pt}ir{\isacharunderscore}{\kern0pt}sub{\isadigit{1}}}\ \isavar{E}\ \isavar{P}\ \isavar{{\isasymGamma}}\ \isavar{cc}\ {\isasymor}\ \isaconst{sri{\isacharunderscore}{\kern0pt}tab{\isacharunderscore}{\kern0pt}re{\isachardot}{\kern0pt}rkc{\isacharunderscore}{\kern0pt}ir{\isacharunderscore}{\kern0pt}hyp}\ \isavar{E}\ \isavar{P}\ \isavar{{\isasymGamma}}\ \isavar{cc}\ {\isasymor}\ \isaconst{sri{\isacharunderscore}{\kern0pt}tab{\isacharunderscore}{\kern0pt}re{\isachardot}{\kern0pt}rkc{\isacharunderscore}{\kern0pt}ir{\isacharunderscore}{\kern0pt}negE}\ \isavar{E}\ \isavar{P}\ \isavar{{\isasymGamma}}\ \isavar{cc}\ {\isasymor}\ \isaconst{sri{\isacharunderscore}{\kern0pt}tab{\isacharunderscore}{\kern0pt}re{\isachardot}{\kern0pt}rkc{\isacharunderscore}{\kern0pt}ir{\isacharunderscore}{\kern0pt}disjI{\isadigit{1}}}\ \isavar{E}\ \isavar{P}\ \isavar{{\isasymGamma}}\ \isavar{cc}\ {\isasymor}\ \isaconst{sri{\isacharunderscore}{\kern0pt}tab{\isacharunderscore}{\kern0pt}re{\isachardot}{\kern0pt}rkc{\isacharunderscore}{\kern0pt}ir{\isacharunderscore}{\kern0pt}disjI{\isadigit{2}}}\ \isavar{E}\ \isavar{P}\ \isavar{{\isasymGamma}}\ \isavar{cc}\ {\isasymor}\ \isaconst{sri{\isacharunderscore}{\kern0pt}tab{\isacharunderscore}{\kern0pt}re{\isachardot}{\kern0pt}rkc{\isacharunderscore}{\kern0pt}ir{\isacharunderscore}{\kern0pt}eq{\isacharunderscore}{\kern0pt}subs}\ \isavar{E}\ \isavar{P}\ \isavar{{\isasymGamma}}\ \isavar{cc}\ {\isasymor}\ \isaconst{sri{\isacharunderscore}{\kern0pt}tab{\isacharunderscore}{\kern0pt}re{\isachardot}{\kern0pt}rkc{\isacharunderscore}{\kern0pt}ir{\isacharunderscore}{\kern0pt}bot{\isacharunderscore}{\kern0pt}TE}\ \isavar{E}\ \isavar{P}\ \isavar{{\isasymGamma}}\ \isavar{cc}\ {\isasymor}\ \isaconst{sri{\isacharunderscore}{\kern0pt}tab{\isacharunderscore}{\kern0pt}re{\isachardot}{\kern0pt}rkc{\isacharunderscore}{\kern0pt}ir{\isacharunderscore}{\kern0pt}conv}\ \isavar{E}\ \isavar{P}\ \isavar{{\isasymGamma}}\ \isavar{cc}\ {\isasymor}\ \isaconst{sri{\isacharunderscore}{\kern0pt}tab{\isacharunderscore}{\kern0pt}re{\isachardot}{\kern0pt}rkc{\isacharunderscore}{\kern0pt}ir{\isacharunderscore}{\kern0pt}convE}\ \isavar{E}\ \isavar{P}\ \isavar{{\isasymGamma}}\ \isavar{cc}\ {\isasymor}\ \isaconst{sri{\isacharunderscore}{\kern0pt}tab{\isacharunderscore}{\kern0pt}re{\isachardot}{\kern0pt}rkc{\isacharunderscore}{\kern0pt}ir{\isacharunderscore}{\kern0pt}conv{\isacharunderscore}{\kern0pt}eq}\ \isavar{E}\ \isavar{P}\ \isavar{{\isasymGamma}}\ \isavar{cc}\ {\isasymor}\ \isaconst{sri{\isacharunderscore}{\kern0pt}tab{\isacharunderscore}{\kern0pt}re{\isachardot}{\kern0pt}rkc{\isacharunderscore}{\kern0pt}ir{\isacharunderscore}{\kern0pt}conv{\isacharunderscore}{\kern0pt}negE}\ \isavar{E}\ \isavar{P}\ \isavar{{\isasymGamma}}\ \isavar{cc}\ {\isasymor}\ \isaconst{sri{\isacharunderscore}{\kern0pt}tab{\isacharunderscore}{\kern0pt}re{\isachardot}{\kern0pt}rkc{\isacharunderscore}{\kern0pt}ir{\isacharunderscore}{\kern0pt}R{\isacharunderscore}{\kern0pt}suc}\ \isavar{E}\ \isavar{P}\ \isavar{{\isasymGamma}}\ \isavar{cc}{\isacharparenright}{\kern0pt}}%
}%
\SNIP{Hybrids-Paper-Statements:context:sri-tab+3-0}{%
\isakeywordONE{context}\isamarkupfalse%
\ sri{\isacharunderscore}{\kern0pt}tab%
}%
\SNIP{Hybrids-Paper-Statements:thm:ante-W+1-0}{%
\isakeywordONE{thm}\isamarkupfalse%
\ ante{\isacharunderscore}{\kern0pt}W%
\isanewline%
}%
\SNIP{Hybrids-Paper-Statements:thm:ante-W+1-1}{%
\isa{{\isasymlbrakk}\isaconst{sri{\isacharunderscore}{\kern0pt}tab}\ \isavar{slt}\ \isavar{sR}\ \isavar{E}\ \isavar{ar}\ \isavar{lv}\ \isavar{ante}{\isacharsemicolon}{\kern0pt}\ \isavar{k}\ {\isasymin}\ \isavar{E}{\isacharsemicolon}{\kern0pt}\ \isaconst{length}\ \isavar{ts}\ {\isacharequal}{\kern0pt}\ \isavar{ar}\ \isavar{k}{\isacharsemicolon}{\kern0pt}\ {\isasymforall}\isabound{t}{\isasymin}\isaconst{set}\ \isavar{ts}{\isachardot}{\kern0pt}\ \isaconst{wftx}\ \isavar{E}\ \isabound{t}{\isasymrbrakk}\ {\isasymLongrightarrow}\ \isaconst{wftx}\ \isavar{E}\ {\isacharparenleft}{\kern0pt}\isavar{ante}\ \isavar{k}\ \isavar{ts}{\isacharparenright}{\kern0pt}}%
}%
\SNIP{Hybrids-Paper-Statements:thm:ante-acc+1-0}{%
\isakeywordONE{thm}\isamarkupfalse%
\ ante{\isacharunderscore}{\kern0pt}acc%
\isanewline%
}%
\SNIP{Hybrids-Paper-Statements:thm:ante-acc+1-1}{%
\isa{{\isasymlbrakk}\isaconst{sri{\isacharunderscore}{\kern0pt}tab}\ \isavar{slt}\ \isavar{sR}\ \isavar{E}\ \isavar{ar}\ \isavar{lv}\ \isavar{ante}{\isacharsemicolon}{\kern0pt}\ \isavar{k}\ {\isasymin}\ \isavar{E}{\isacharsemicolon}{\kern0pt}\ {\isadigit{0}}\ {\isacharless}{\kern0pt}\ \isavar{ar}\ \isavar{k}{\isasymrbrakk}\ {\isasymLongrightarrow}\ \isaconst{wf{\isacharunderscore}{\kern0pt}on}\ \isactrlbold {\isasymnat}\ {\isacharbraceleft}{\kern0pt}{\isacharparenleft}{\kern0pt}\isabound{x}{\isacharcomma}{\kern0pt}\ \isabound{y}{\isacharparenright}{\kern0pt}{\isachardot}{\kern0pt}\ \isavar{slt}\ {\isacharparenleft}{\kern0pt}\isavar{lv}\ \isavar{k}{\isacharparenright}{\kern0pt}\ \isabound{x}\ \isabound{y}{\isacharbraceright}{\kern0pt}\ {\isasymor}\ {\isacharparenleft}{\kern0pt}{\isasymforall}\isabound{ts}{\isachardot}{\kern0pt}\ \isaconst{length}\ \isabound{ts}\ {\isacharequal}{\kern0pt}\ \isavar{ar}\ \isavar{k}\ {\isasymlongrightarrow}\ {\isacharparenleft}{\kern0pt}{\isasymexists}\isabound{{\isasympsi}}{\isachardot}{\kern0pt}\ \isavar{ante}\ \isavar{k}\ \isabound{ts}\ {\isacharequal}{\kern0pt}\ \isaconst{sri{\isacharunderscore}{\kern0pt}acc}\ {\isacharparenleft}{\kern0pt}\isavar{sR}\ {\isacharparenleft}{\kern0pt}\isavar{lv}\ \isavar{k}{\isacharparenright}{\kern0pt}{\isacharparenright}{\kern0pt}\ \isactrlbold {\isasymcdot}\ \isaconst{hd}\ \isabound{ts}\ \isactrlbold {\isasymand}\ \isabound{{\isasympsi}}{\isacharparenright}{\kern0pt}{\isacharparenright}{\kern0pt}\ {\isasymor}\ {\isacharparenleft}{\kern0pt}{\isasymforall}\isabound{ns}{\isachardot}{\kern0pt}\ \isaconst{length}\ \isabound{ns}\ {\isacharequal}{\kern0pt}\ \isavar{ar}\ \isavar{k}\ {\isasymlongrightarrow}\ \isaconst{sri{\isacharunderscore}{\kern0pt}ok}\ \isavar{E}\ {\isacharparenleft}{\kern0pt}{\isasymlambda}\isabound{j}{\isachardot}{\kern0pt}\ \isavar{lv}\ \isabound{j}\ {\isacharless}{\kern0pt}\ \isavar{lv}\ \isavar{k}{\isacharparenright}{\kern0pt}\ {\isacharparenleft}{\kern0pt}\isavar{ante}\ \isavar{k}\ {\isacharparenleft}{\kern0pt}\isaconst{map}\ \isaconst{trm{\isacharunderscore}{\kern0pt}num}\ \isabound{ns}{\isacharparenright}{\kern0pt}{\isacharparenright}{\kern0pt}{\isacharparenright}{\kern0pt}}%
}%
\SNIP{Hybrids-Paper-Statements:thm:ante-gd+1-0}{%
\isakeywordONE{thm}\isamarkupfalse%
\ ante{\isacharunderscore}{\kern0pt}gd%
\isanewline%
}%
\SNIP{Hybrids-Paper-Statements:thm:ante-gd+1-1}{%
\isa{{\isasymlbrakk}\isaconst{sri{\isacharunderscore}{\kern0pt}tab}\ \isavar{slt}\ \isavar{sR}\ \isavar{E}\ \isavar{ar}\ \isavar{lv}\ \isavar{ante}{\isacharsemicolon}{\kern0pt}\ \isavar{k}\ {\isasymin}\ \isavar{E}{\isacharsemicolon}{\kern0pt}\ \isaconst{length}\ \isavar{ns}\ {\isacharequal}{\kern0pt}\ \isavar{ar}\ \isavar{k}{\isasymrbrakk}\ {\isasymLongrightarrow}\ \isaconst{sri{\isacharunderscore}{\kern0pt}gd}\ \isavar{slt}\ \isavar{sR}\ \isavar{E}\ \isavar{lv}\ \isavar{ar}\ {\isacharparenleft}{\kern0pt}\isavar{lv}\ \isavar{k}{\isacharparenright}{\kern0pt}\ {\isacharparenleft}{\kern0pt}if\ {\isadigit{0}}\ {\isacharless}{\kern0pt}\ \isavar{ar}\ \isavar{k}\ then\ \isaconst{hd}\ \isavar{ns}\ else\ {\isadigit{0}}{\isacharparenright}{\kern0pt}\ {\isacharbraceleft}{\kern0pt}{\isacharbraceright}{\kern0pt}\ {\isacharbraceleft}{\kern0pt}{\isacharbraceright}{\kern0pt}\ {\isacharparenleft}{\kern0pt}\isavar{ante}\ \isavar{k}\ {\isacharparenleft}{\kern0pt}\isaconst{map}\ \isaconst{trm{\isacharunderscore}{\kern0pt}num}\ \isavar{ns}{\isacharparenright}{\kern0pt}{\isacharparenright}{\kern0pt}}%
}%
\SNIP{Hybrids-Paper-Statements:thm:ante-subf+1-0}{%
\isakeywordONE{thm}\isamarkupfalse%
\ ante{\isacharunderscore}{\kern0pt}subf%
\isanewline%
}%
\SNIP{Hybrids-Paper-Statements:thm:ante-subf+1-1}{%
\isa{{\isasymlbrakk}\isaconst{sri{\isacharunderscore}{\kern0pt}tab}\ \isavar{slt}\ \isavar{sR}\ \isavar{E}\ \isavar{ar}\ \isavar{lv}\ \isavar{ante}{\isacharsemicolon}{\kern0pt}\ \isavar{k}\ {\isasymin}\ \isavar{E}{\isacharsemicolon}{\kern0pt}\ \isaconst{length}\ \isavar{ts}\ {\isacharequal}{\kern0pt}\ \isavar{ar}\ \isavar{k}{\isasymrbrakk}\ {\isasymLongrightarrow}\ \isavar{{\isasymsigma}}\ {\isasymdownharpoonleft}\ \isavar{ante}\ \isavar{k}\ \isavar{ts}\ {\isacharequal}{\kern0pt}\ \isavar{ante}\ \isavar{k}\ {\isacharparenleft}{\kern0pt}\isaconst{map}\ {\isacharparenleft}{\kern0pt}{\isacharparenleft}{\kern0pt}{\isasymdownharpoonleft}{\isacharparenright}{\kern0pt}\ \isavar{{\isasymsigma}}{\isacharparenright}{\kern0pt}\ \isavar{ts}{\isacharparenright}{\kern0pt}}%
}%
\SNIP{Hybrids-Paper-Statements:thm:app-spine-snoc+1-0}{%
\isakeywordONE{thm}\isamarkupfalse%
\ app{\isacharunderscore}{\kern0pt}spine{\isacharunderscore}{\kern0pt}snoc%
\isanewline%
}%
\SNIP{Hybrids-Paper-Statements:thm:app-spine-snoc+1-1}{%
\isa{\isaconst{sri{\isacharunderscore}{\kern0pt}tab}\ \isavar{slt}\ \isavar{sR}\ \isavar{E}\ \isavar{ar}\ \isavar{lv}\ \isavar{ante}\ {\isasymLongrightarrow}\ \isaconst{app{\isacharunderscore}{\kern0pt}spine}\ \isavar{t}\ {\isacharparenleft}{\kern0pt}\isavar{xs}\ {\isacharat}{\kern0pt}\ {\isacharbrackleft}{\kern0pt}\isavar{y}{\isacharbrackright}{\kern0pt}{\isacharparenright}{\kern0pt}\ {\isacharequal}{\kern0pt}\ \isaconst{app{\isacharunderscore}{\kern0pt}spine}\ \isavar{t}\ \isavar{xs}\ \isactrlbold {\isasymcdot}\ \isavar{y}}%
}%
\SNIP{Hybrids-Paper-Statements:thm:rkr-isF-E+1-0}{%
\isakeywordONE{thm}\isamarkupfalse%
\ rkr{\isacharunderscore}{\kern0pt}isF{\isacharunderscore}{\kern0pt}E%
\isanewline%
}%
\SNIP{Hybrids-Paper-Statements:thm:rkr-isF-E+1-1}{%
\isa{{\isasymlbrakk}\isaconst{sri{\isacharunderscore}{\kern0pt}tab}\ \isavar{slt}\ \isavar{sR}\ \isavar{E}\ \isavar{ar}\ \isavar{lv}\ \isavar{ante}{\isacharsemicolon}{\kern0pt}\ \isaconst{sri{\isacharunderscore}{\kern0pt}tab{\isachardot}{\kern0pt}rkr{\isacharunderscore}{\kern0pt}isF}\ \isavar{E}\ \isavar{ar}\ \isavar{t}{\isasymrbrakk}\ {\isasymLongrightarrow}\ \isavar{t}\ {\isacharequal}{\kern0pt}\ \isaconst{sri{\isacharunderscore}{\kern0pt}F}\ {\isacharparenleft}{\kern0pt}\isaconst{rkr{\isacharunderscore}{\kern0pt}op}\ {\isacharparenleft}{\kern0pt}\isaconst{fst}\ {\isacharparenleft}{\kern0pt}\isaconst{rkr{\isacharunderscore}{\kern0pt}sp}\ \isavar{t}{\isacharparenright}{\kern0pt}{\isacharparenright}{\kern0pt}{\isacharparenright}{\kern0pt}\ {\isacharparenleft}{\kern0pt}\isaconst{take}\ {\isacharparenleft}{\kern0pt}\isavar{ar}\ {\isacharparenleft}{\kern0pt}\isaconst{rkr{\isacharunderscore}{\kern0pt}op}\ {\isacharparenleft}{\kern0pt}\isaconst{fst}\ {\isacharparenleft}{\kern0pt}\isaconst{rkr{\isacharunderscore}{\kern0pt}sp}\ \isavar{t}{\isacharparenright}{\kern0pt}{\isacharparenright}{\kern0pt}{\isacharparenright}{\kern0pt}{\isacharparenright}{\kern0pt}\ {\isacharparenleft}{\kern0pt}\isaconst{snd}\ {\isacharparenleft}{\kern0pt}\isaconst{rkr{\isacharunderscore}{\kern0pt}sp}\ \isavar{t}{\isacharparenright}{\kern0pt}{\isacharparenright}{\kern0pt}{\isacharparenright}{\kern0pt}\ {\isacharparenleft}{\kern0pt}\isaconst{nthu}\ {\isacharparenleft}{\kern0pt}\isaconst{snd}\ {\isacharparenleft}{\kern0pt}\isaconst{rkr{\isacharunderscore}{\kern0pt}sp}\ \isavar{t}{\isacharparenright}{\kern0pt}{\isacharparenright}{\kern0pt}\ {\isacharparenleft}{\kern0pt}\isavar{ar}\ {\isacharparenleft}{\kern0pt}\isaconst{rkr{\isacharunderscore}{\kern0pt}op}\ {\isacharparenleft}{\kern0pt}\isaconst{fst}\ {\isacharparenleft}{\kern0pt}\isaconst{rkr{\isacharunderscore}{\kern0pt}sp}\ \isavar{t}{\isacharparenright}{\kern0pt}{\isacharparenright}{\kern0pt}{\isacharparenright}{\kern0pt}{\isacharparenright}{\kern0pt}{\isacharparenright}{\kern0pt}\isasep\isanewline%
}%
\SNIP{Hybrids-Paper-Statements:thm:rkr-isF-E+1-2}{%
{\isasymlbrakk}\isaconst{sri{\isacharunderscore}{\kern0pt}tab}\ \isavar{slt}\ \isavar{sR}\ \isavar{E}\ \isavar{ar}\ \isavar{lv}\ \isavar{ante}{\isacharsemicolon}{\kern0pt}\ \isaconst{sri{\isacharunderscore}{\kern0pt}tab{\isachardot}{\kern0pt}rkr{\isacharunderscore}{\kern0pt}isF}\ \isavar{E}\ \isavar{ar}\ \isavar{t}{\isasymrbrakk}\ {\isasymLongrightarrow}\ \isaconst{length}\ {\isacharparenleft}{\kern0pt}\isaconst{take}\ {\isacharparenleft}{\kern0pt}\isavar{ar}\ {\isacharparenleft}{\kern0pt}\isaconst{rkr{\isacharunderscore}{\kern0pt}op}\ {\isacharparenleft}{\kern0pt}\isaconst{fst}\ {\isacharparenleft}{\kern0pt}\isaconst{rkr{\isacharunderscore}{\kern0pt}sp}\ \isavar{t}{\isacharparenright}{\kern0pt}{\isacharparenright}{\kern0pt}{\isacharparenright}{\kern0pt}{\isacharparenright}{\kern0pt}\ {\isacharparenleft}{\kern0pt}\isaconst{snd}\ {\isacharparenleft}{\kern0pt}\isaconst{rkr{\isacharunderscore}{\kern0pt}sp}\ \isavar{t}{\isacharparenright}{\kern0pt}{\isacharparenright}{\kern0pt}{\isacharparenright}{\kern0pt}\ {\isacharequal}{\kern0pt}\ \isavar{ar}\ {\isacharparenleft}{\kern0pt}\isaconst{rkr{\isacharunderscore}{\kern0pt}op}\ {\isacharparenleft}{\kern0pt}\isaconst{fst}\ {\isacharparenleft}{\kern0pt}\isaconst{rkr{\isacharunderscore}{\kern0pt}sp}\ \isavar{t}{\isacharparenright}{\kern0pt}{\isacharparenright}{\kern0pt}{\isacharparenright}{\kern0pt}\isasep\isanewline%
}%
\SNIP{Hybrids-Paper-Statements:thm:rkr-isF-E+1-3}{%
{\isasymlbrakk}\isaconst{sri{\isacharunderscore}{\kern0pt}tab}\ \isavar{slt}\ \isavar{sR}\ \isavar{E}\ \isavar{ar}\ \isavar{lv}\ \isavar{ante}{\isacharsemicolon}{\kern0pt}\ \isaconst{sri{\isacharunderscore}{\kern0pt}tab{\isachardot}{\kern0pt}rkr{\isacharunderscore}{\kern0pt}isF}\ \isavar{E}\ \isavar{ar}\ \isavar{t}{\isasymrbrakk}\ {\isasymLongrightarrow}\ \isaconst{rkr{\isacharunderscore}{\kern0pt}op}\ {\isacharparenleft}{\kern0pt}\isaconst{fst}\ {\isacharparenleft}{\kern0pt}\isaconst{rkr{\isacharunderscore}{\kern0pt}sp}\ \isavar{t}{\isacharparenright}{\kern0pt}{\isacharparenright}{\kern0pt}\ {\isasymin}\ \isavar{E}}%
}%
\SNIP{Hybrids-Paper-Statements:thm:rku-S+1-0}{%
\isakeywordONE{thm}\isamarkupfalse%
\ rku{\isacharunderscore}{\kern0pt}S%
\isanewline%
}%
\SNIP{Hybrids-Paper-Statements:thm:rku-S+1-1}{%
\isa{\isaconst{sri{\isacharunderscore}{\kern0pt}tab}\ \isavar{slt}\ \isavar{sR}\ \isavar{E}\ \isavar{ar}\ \isavar{lv}\ \isavar{ante}\ {\isasymLongrightarrow}\ \isaconst{rku{\isacharunderscore}{\kern0pt}ren}\ {\isacharparenleft}{\kern0pt}\isaconst{sri{\isacharunderscore}{\kern0pt}tab{\isachardot}{\kern0pt}rku{\isacharunderscore}{\kern0pt}i}\ \isavar{E}\ \isavar{ar}\ \isavar{lv}\ \isavar{ante}{\isacharparenright}{\kern0pt}\ {\isacharparenleft}{\kern0pt}{\isacharbrackleft}{\kern0pt}\isavar{v}{\isasymZpinj}\isavar{s}{\isacharbrackright}{\kern0pt}\isavar{t}{\isacharparenright}{\kern0pt}\ {\isacharequal}{\kern0pt}\ {\isacharbrackleft}{\kern0pt}\isavar{v}{\isasymZpinj}\isaconst{rku{\isacharunderscore}{\kern0pt}ren}\ {\isacharparenleft}{\kern0pt}\isaconst{sri{\isacharunderscore}{\kern0pt}tab{\isachardot}{\kern0pt}rku{\isacharunderscore}{\kern0pt}i}\ \isavar{E}\ \isavar{ar}\ \isavar{lv}\ \isavar{ante}{\isacharparenright}{\kern0pt}\ \isavar{s}{\isacharbrackright}{\kern0pt}\isaconst{rku{\isacharunderscore}{\kern0pt}ren}\ {\isacharparenleft}{\kern0pt}\isaconst{sri{\isacharunderscore}{\kern0pt}tab{\isachardot}{\kern0pt}rku{\isacharunderscore}{\kern0pt}i}\ \isavar{E}\ \isavar{ar}\ \isavar{lv}\ \isavar{ante}{\isacharparenright}{\kern0pt}\ \isavar{t}\isasep\isanewline%
}%
\SNIP{Hybrids-Paper-Statements:thm:rku-S+1-2}{%
\isaconst{sri{\isacharunderscore}{\kern0pt}tab}\ \isavar{slt}\ \isavar{sR}\ \isavar{E}\ \isavar{ar}\ \isavar{lv}\ \isavar{ante}\ {\isasymLongrightarrow}\ \isaconst{rku{\isacharunderscore}{\kern0pt}ren}\ {\isacharparenleft}{\kern0pt}\isaconst{sri{\isacharunderscore}{\kern0pt}tab{\isachardot}{\kern0pt}rku{\isacharunderscore}{\kern0pt}i}\ \isavar{E}\ \isavar{ar}\ \isavar{lv}\ \isavar{ante}{\isacharparenright}{\kern0pt}\ {\isacharparenleft}{\kern0pt}\isaconst{lift}\ \isavar{v}\ \isavar{n}\ \isavar{t}{\isacharparenright}{\kern0pt}\ {\isacharequal}{\kern0pt}\ \isaconst{lift}\ \isavar{v}\ \isavar{n}\ {\isacharparenleft}{\kern0pt}\isaconst{rku{\isacharunderscore}{\kern0pt}ren}\ {\isacharparenleft}{\kern0pt}\isaconst{sri{\isacharunderscore}{\kern0pt}tab{\isachardot}{\kern0pt}rku{\isacharunderscore}{\kern0pt}i}\ \isavar{E}\ \isavar{ar}\ \isavar{lv}\ \isavar{ante}{\isacharparenright}{\kern0pt}\ \isavar{t}{\isacharparenright}{\kern0pt}\isasep\isanewline%
}%
\SNIP{Hybrids-Paper-Statements:thm:rku-S+1-3}{%
\isaconst{sri{\isacharunderscore}{\kern0pt}tab}\ \isavar{slt}\ \isavar{sR}\ \isavar{E}\ \isavar{ar}\ \isavar{lv}\ \isavar{ante}\ {\isasymLongrightarrow}\ \isaconst{rku{\isacharunderscore}{\kern0pt}ren}\ {\isacharparenleft}{\kern0pt}\isaconst{sri{\isacharunderscore}{\kern0pt}tab{\isachardot}{\kern0pt}rku{\isacharunderscore}{\kern0pt}i}\ \isavar{E}\ \isavar{ar}\ \isavar{lv}\ \isavar{ante}{\isacharparenright}{\kern0pt}\ {\isacharbar}{\kern0pt}{\isacharbackquote}{\kern0pt}{\isacharbar}{\kern0pt}\ {\isacharbrackleft}{\kern0pt}\isavar{v}{\isasymZpinj}\isavar{s}{\isacharbrackright}{\kern0pt}\isavar{{\isasymGamma}}\ {\isacharequal}{\kern0pt}\ {\isacharbrackleft}{\kern0pt}\isavar{v}{\isasymZpinj}\isaconst{rku{\isacharunderscore}{\kern0pt}ren}\ {\isacharparenleft}{\kern0pt}\isaconst{sri{\isacharunderscore}{\kern0pt}tab{\isachardot}{\kern0pt}rku{\isacharunderscore}{\kern0pt}i}\ \isavar{E}\ \isavar{ar}\ \isavar{lv}\ \isavar{ante}{\isacharparenright}{\kern0pt}\ \isavar{s}{\isacharbrackright}{\kern0pt}{\isacharparenleft}{\kern0pt}\isaconst{rku{\isacharunderscore}{\kern0pt}ren}\ {\isacharparenleft}{\kern0pt}\isaconst{sri{\isacharunderscore}{\kern0pt}tab{\isachardot}{\kern0pt}rku{\isacharunderscore}{\kern0pt}i}\ \isavar{E}\ \isavar{ar}\ \isavar{lv}\ \isavar{ante}{\isacharparenright}{\kern0pt}\ {\isacharbar}{\kern0pt}{\isacharbackquote}{\kern0pt}{\isacharbar}{\kern0pt}\ \isavar{{\isasymGamma}}{\isacharparenright}{\kern0pt}\isasep\isanewline%
}%
\SNIP{Hybrids-Paper-Statements:thm:rku-S+1-4}{%
\isaconst{sri{\isacharunderscore}{\kern0pt}tab}\ \isavar{slt}\ \isavar{sR}\ \isavar{E}\ \isavar{ar}\ \isavar{lv}\ \isavar{ante}\ {\isasymLongrightarrow}\ \isaconst{rku{\isacharunderscore}{\kern0pt}ren}\ {\isacharparenleft}{\kern0pt}\isaconst{sri{\isacharunderscore}{\kern0pt}tab{\isachardot}{\kern0pt}rku{\isacharunderscore}{\kern0pt}i}\ \isavar{E}\ \isavar{ar}\ \isavar{lv}\ \isavar{ante}{\isacharparenright}{\kern0pt}\ {\isacharbar}{\kern0pt}{\isacharbackquote}{\kern0pt}{\isacharbar}{\kern0pt}\ \isaconst{lift}\ \isavar{v}\ \isavar{n}\ \isavar{{\isasymGamma}}\ {\isacharequal}{\kern0pt}\ \isaconst{lift}\ \isavar{v}\ \isavar{n}\ {\isacharparenleft}{\kern0pt}\isaconst{rku{\isacharunderscore}{\kern0pt}ren}\ {\isacharparenleft}{\kern0pt}\isaconst{sri{\isacharunderscore}{\kern0pt}tab{\isachardot}{\kern0pt}rku{\isacharunderscore}{\kern0pt}i}\ \isavar{E}\ \isavar{ar}\ \isavar{lv}\ \isavar{ante}{\isacharparenright}{\kern0pt}\ {\isacharbar}{\kern0pt}{\isacharbackquote}{\kern0pt}{\isacharbar}{\kern0pt}\ \isavar{{\isasymGamma}}{\isacharparenright}{\kern0pt}\isasep\isanewline%
}%
\SNIP{Hybrids-Paper-Statements:thm:rku-S+1-5}{%
\isaconst{sri{\isacharunderscore}{\kern0pt}tab}\ \isavar{slt}\ \isavar{sR}\ \isavar{E}\ \isavar{ar}\ \isavar{lv}\ \isavar{ante}\ {\isasymLongrightarrow}\ \isaconst{free}\ \isavar{i}\ {\isacharparenleft}{\kern0pt}\isaconst{rku{\isacharunderscore}{\kern0pt}ren}\ {\isacharparenleft}{\kern0pt}\isaconst{sri{\isacharunderscore}{\kern0pt}tab{\isachardot}{\kern0pt}rku{\isacharunderscore}{\kern0pt}i}\ \isavar{E}\ \isavar{ar}\ \isavar{lv}\ \isavar{ante}{\isacharparenright}{\kern0pt}\ {\isacharbar}{\kern0pt}{\isacharbackquote}{\kern0pt}{\isacharbar}{\kern0pt}\ \isavar{{\isasymGamma}}{\isacharparenright}{\kern0pt}\ {\isacharequal}{\kern0pt}\ \isaconst{free}\ \isavar{i}\ \isavar{{\isasymGamma}}\isasep\isanewline%
}%
\SNIP{Hybrids-Paper-Statements:thm:rku-S+1-6}{%
{\isasymlbrakk}\isaconst{sri{\isacharunderscore}{\kern0pt}tab}\ \isavar{slt}\ \isavar{sR}\ \isavar{E}\ \isavar{ar}\ \isavar{lv}\ \isavar{ante}{\isacharsemicolon}{\kern0pt}\ \isaconst{wfc}\ \isavar{{\isasymGamma}}{\isasymrbrakk}\ {\isasymLongrightarrow}\ \isaconst{rku{\isacharunderscore}{\kern0pt}ren}\ {\isacharparenleft}{\kern0pt}\isaconst{sri{\isacharunderscore}{\kern0pt}tab{\isachardot}{\kern0pt}rku{\isacharunderscore}{\kern0pt}i}\ \isavar{E}\ \isavar{ar}\ \isavar{lv}\ \isavar{ante}{\isacharparenright}{\kern0pt}\ {\isacharbar}{\kern0pt}{\isacharbackquote}{\kern0pt}{\isacharbar}{\kern0pt}\ \isavar{{\isasymGamma}}\ {\isacharequal}{\kern0pt}\ \isavar{{\isasymGamma}}\isasep\isanewline%
}%
\SNIP{Hybrids-Paper-Statements:thm:rku-S+1-7}{%
{\isasymlbrakk}\isaconst{sri{\isacharunderscore}{\kern0pt}tab}\ \isavar{slt}\ \isavar{sR}\ \isavar{E}\ \isavar{ar}\ \isavar{lv}\ \isavar{ante}{\isacharsemicolon}{\kern0pt}\ \isaconst{wft}\ \isavar{t}{\isasymrbrakk}\ {\isasymLongrightarrow}\ \isaconst{rku{\isacharunderscore}{\kern0pt}ren}\ {\isacharparenleft}{\kern0pt}\isaconst{sri{\isacharunderscore}{\kern0pt}tab{\isachardot}{\kern0pt}rku{\isacharunderscore}{\kern0pt}i}\ \isavar{E}\ \isavar{ar}\ \isavar{lv}\ \isavar{ante}{\isacharparenright}{\kern0pt}\ \isavar{t}\ {\isacharequal}{\kern0pt}\ \isavar{t}\isasep\isanewline%
}%
\SNIP{Hybrids-Paper-Statements:thm:rku-S+1-8}{%
\isaconst{sri{\isacharunderscore}{\kern0pt}tab}\ \isavar{slt}\ \isavar{sR}\ \isavar{E}\ \isavar{ar}\ \isavar{lv}\ \isavar{ante}\ {\isasymLongrightarrow}\ \isaconst{rku{\isacharunderscore}{\kern0pt}ren}\ {\isacharparenleft}{\kern0pt}\isaconst{sri{\isacharunderscore}{\kern0pt}tab{\isachardot}{\kern0pt}rku{\isacharunderscore}{\kern0pt}i}\ \isavar{E}\ \isavar{ar}\ \isavar{lv}\ \isavar{ante}{\isacharparenright}{\kern0pt}\ {\isacharparenleft}{\kern0pt}\isaconst{bsub}\ \isavar{t}\ \isavar{b}{\isacharparenright}{\kern0pt}\ {\isacharequal}{\kern0pt}\ \isaconst{bsub}\ {\isacharparenleft}{\kern0pt}\isaconst{rku{\isacharunderscore}{\kern0pt}ren}\ {\isacharparenleft}{\kern0pt}\isaconst{sri{\isacharunderscore}{\kern0pt}tab{\isachardot}{\kern0pt}rku{\isacharunderscore}{\kern0pt}i}\ \isavar{E}\ \isavar{ar}\ \isavar{lv}\ \isavar{ante}{\isacharparenright}{\kern0pt}\ \isavar{t}{\isacharparenright}{\kern0pt}\ {\isacharparenleft}{\kern0pt}\isaconst{rku{\isacharunderscore}{\kern0pt}ren}\ {\isacharparenleft}{\kern0pt}\isaconst{sri{\isacharunderscore}{\kern0pt}tab{\isachardot}{\kern0pt}rku{\isacharunderscore}{\kern0pt}i}\ \isavar{E}\ \isavar{ar}\ \isavar{lv}\ \isavar{ante}{\isacharparenright}{\kern0pt}\ \isavar{b}{\isacharparenright}{\kern0pt}}%
}%
\SNIP{Hybrids-Paper-Statements:thm:rku-Tk-ante+1-0}{%
\isakeywordONE{thm}\isamarkupfalse%
\ rku{\isacharunderscore}{\kern0pt}Tk{\isacharunderscore}{\kern0pt}ante%
\isanewline%
}%
\SNIP{Hybrids-Paper-Statements:thm:rku-Tk-ante+1-1}{%
\isa{{\isasymlbrakk}\isaconst{sri{\isacharunderscore}{\kern0pt}tab}\ \isavar{slt}\ \isavar{sR}\ \isavar{E}\ \isavar{ar}\ \isavar{lv}\ \isavar{ante}{\isacharsemicolon}{\kern0pt}\ \isavar{k}\ {\isasymin}\ \isavar{E}{\isacharsemicolon}{\kern0pt}\ \isaconst{length}\ \isavar{ts}\ {\isacharequal}{\kern0pt}\ \isavar{ar}\ \isavar{k}{\isasymrbrakk}\ {\isasymLongrightarrow}\ \isavar{ante}\ \isavar{k}\ \isavar{ts}\ {\isacharequal}{\kern0pt}\ \isaconst{trm{\isacharunderscore}{\kern0pt}subf}\ {\isacharparenleft}{\kern0pt}\isaconst{rku{\isacharunderscore}{\kern0pt}slf}\ \isavar{ts}{\isacharparenright}{\kern0pt}\ {\isacharparenleft}{\kern0pt}\isaconst{sri{\isacharunderscore}{\kern0pt}tab{\isachardot}{\kern0pt}rku{\isacharunderscore}{\kern0pt}Tk}\ \isavar{ar}\ \isavar{ante}\ \isavar{k}{\isacharparenright}{\kern0pt}}%
}%
\SNIP{Hybrids-Paper-Statements:thm:rku-Tk-fresh+1-0}{%
\isakeywordONE{thm}\isamarkupfalse%
\ rku{\isacharunderscore}{\kern0pt}Tk{\isacharunderscore}{\kern0pt}fresh%
\isanewline%
}%
\SNIP{Hybrids-Paper-Statements:thm:rku-Tk-fresh+1-1}{%
\isa{{\isasymlbrakk}\isaconst{sri{\isacharunderscore}{\kern0pt}tab}\ \isavar{slt}\ \isavar{sR}\ \isavar{E}\ \isavar{ar}\ \isavar{lv}\ \isavar{ante}{\isacharsemicolon}{\kern0pt}\ \isavar{k}\ {\isasymin}\ \isavar{E}{\isasymrbrakk}\ {\isasymLongrightarrow}\ \isaconst{fresh}\ {\isacharparenleft}{\kern0pt}\isavar{ar}\ \isavar{k}{\isacharparenright}{\kern0pt}\ {\isacharparenleft}{\kern0pt}\isaconst{sri{\isacharunderscore}{\kern0pt}tab{\isachardot}{\kern0pt}rku{\isacharunderscore}{\kern0pt}Tk}\ \isavar{ar}\ \isavar{ante}\ \isavar{k}{\isacharparenright}{\kern0pt}}%
}%
\SNIP{Hybrids-Paper-Statements:thm:rku-host-here+1-0}{%
\isakeywordONE{thm}\isamarkupfalse%
\ rku{\isacharunderscore}{\kern0pt}host{\isacharunderscore}{\kern0pt}here%
\isanewline%
}%
\SNIP{Hybrids-Paper-Statements:thm:rku-host-here+1-1}{%
\isa{\isaconst{sri{\isacharunderscore}{\kern0pt}tab}\ \isavar{slt}\ \isavar{sR}\ \isavar{E}\ \isavar{ar}\ \isavar{lv}\ \isavar{ante}\ {\isasymLongrightarrow}\ \isaconst{sri{\isacharunderscore}{\kern0pt}host}\ \isavar{slt}\ \isavar{sR}\ \isavar{E}\ \isavar{ar}\ \isavar{lv}\ \isavar{ante}\ \isaconst{sri{\isacharunderscore}{\kern0pt}noX}}%
}%
\SNIP{Hybrids-Paper-Statements:thm:rku-rnS-wfc+1-0}{%
\isakeywordONE{thm}\isamarkupfalse%
\ rku{\isacharunderscore}{\kern0pt}rnS{\isacharunderscore}{\kern0pt}wfc%
\isanewline%
}%
\SNIP{Hybrids-Paper-Statements:thm:rku-rnS-wfc+1-1}{%
\isa{{\isasymlbrakk}\isaconst{sri{\isacharunderscore}{\kern0pt}tab}\ \isavar{slt}\ \isavar{sR}\ \isavar{E}\ \isavar{ar}\ \isavar{lv}\ \isavar{ante}{\isacharsemicolon}{\kern0pt}\ \isaconst{wfc}\ \isavar{{\isasymGamma}}{\isasymrbrakk}\ {\isasymLongrightarrow}\ \isaconst{rku{\isacharunderscore}{\kern0pt}ren}\ {\isacharparenleft}{\kern0pt}\isaconst{sri{\isacharunderscore}{\kern0pt}tab{\isachardot}{\kern0pt}rku{\isacharunderscore}{\kern0pt}i}\ \isavar{E}\ \isavar{ar}\ \isavar{lv}\ \isavar{ante}{\isacharparenright}{\kern0pt}\ {\isacharbar}{\kern0pt}{\isacharbackquote}{\kern0pt}{\isacharbar}{\kern0pt}\ \isavar{{\isasymGamma}}\ {\isacharequal}{\kern0pt}\ \isavar{{\isasymGamma}}}%
}%
\SNIP{Hybrids-Paper-Statements:thm:rku-rn-F+1-0}{%
\isakeywordONE{thm}\isamarkupfalse%
\ rku{\isacharunderscore}{\kern0pt}rn{\isacharunderscore}{\kern0pt}F%
\isanewline%
}%
\SNIP{Hybrids-Paper-Statements:thm:rku-rn-F+1-1}{%
\isa{\isaconst{sri{\isacharunderscore}{\kern0pt}tab}\ \isavar{slt}\ \isavar{sR}\ \isavar{E}\ \isavar{ar}\ \isavar{lv}\ \isavar{ante}\ {\isasymLongrightarrow}\ \isaconst{rku{\isacharunderscore}{\kern0pt}ren}\ {\isacharparenleft}{\kern0pt}\isaconst{sri{\isacharunderscore}{\kern0pt}tab{\isachardot}{\kern0pt}rku{\isacharunderscore}{\kern0pt}i}\ \isavar{E}\ \isavar{ar}\ \isavar{lv}\ \isavar{ante}{\isacharparenright}{\kern0pt}\ {\isacharparenleft}{\kern0pt}\isaconst{sri{\isacharunderscore}{\kern0pt}F}\ \isavar{k}\ \isavar{ts}\ \isavar{b}{\isacharparenright}{\kern0pt}\ {\isacharequal}{\kern0pt}\ \isaconst{sri{\isacharunderscore}{\kern0pt}F}\ {\isacharparenleft}{\kern0pt}\isaconst{sri{\isacharunderscore}{\kern0pt}tab{\isachardot}{\kern0pt}rku{\isacharunderscore}{\kern0pt}i}\ \isavar{E}\ \isavar{ar}\ \isavar{lv}\ \isavar{ante}\ \isavar{k}{\isacharparenright}{\kern0pt}\ {\isacharparenleft}{\kern0pt}\isaconst{map}\ {\isacharparenleft}{\kern0pt}\isaconst{rku{\isacharunderscore}{\kern0pt}ren}\ {\isacharparenleft}{\kern0pt}\isaconst{sri{\isacharunderscore}{\kern0pt}tab{\isachardot}{\kern0pt}rku{\isacharunderscore}{\kern0pt}i}\ \isavar{E}\ \isavar{ar}\ \isavar{lv}\ \isavar{ante}{\isacharparenright}{\kern0pt}{\isacharparenright}{\kern0pt}\ \isavar{ts}{\isacharparenright}{\kern0pt}\ {\isacharparenleft}{\kern0pt}\isaconst{rku{\isacharunderscore}{\kern0pt}ren}\ {\isacharparenleft}{\kern0pt}\isaconst{sri{\isacharunderscore}{\kern0pt}tab{\isachardot}{\kern0pt}rku{\isacharunderscore}{\kern0pt}i}\ \isavar{E}\ \isavar{ar}\ \isavar{lv}\ \isavar{ante}{\isacharparenright}{\kern0pt}\ \isavar{b}{\isacharparenright}{\kern0pt}}%
}%
\SNIP{Hybrids-Paper-Statements:thm:rku-rn-hstep+1-0}{%
\isakeywordONE{thm}\isamarkupfalse%
\ rku{\isacharunderscore}{\kern0pt}rn{\isacharunderscore}{\kern0pt}hstep%
\isanewline%
}%
\SNIP{Hybrids-Paper-Statements:thm:rku-rn-hstep+1-1}{%
\isa{{\isasymlbrakk}\isaconst{sri{\isacharunderscore}{\kern0pt}tab}\ \isavar{slt}\ \isavar{sR}\ \isavar{E}\ \isavar{ar}\ \isavar{lv}\ \isavar{ante}{\isacharsemicolon}{\kern0pt}\ \isaconst{hstep}\ \isavar{c}\ \isavar{c{\isacharprime}{\kern0pt}}{\isasymrbrakk}\ {\isasymLongrightarrow}\ \isaconst{hstep}\ {\isacharparenleft}{\kern0pt}\isaconst{rku{\isacharunderscore}{\kern0pt}ren}\ {\isacharparenleft}{\kern0pt}\isaconst{sri{\isacharunderscore}{\kern0pt}tab{\isachardot}{\kern0pt}rku{\isacharunderscore}{\kern0pt}i}\ \isavar{E}\ \isavar{ar}\ \isavar{lv}\ \isavar{ante}{\isacharparenright}{\kern0pt}\ \isavar{c}{\isacharparenright}{\kern0pt}\ {\isacharparenleft}{\kern0pt}\isaconst{rku{\isacharunderscore}{\kern0pt}ren}\ {\isacharparenleft}{\kern0pt}\isaconst{sri{\isacharunderscore}{\kern0pt}tab{\isachardot}{\kern0pt}rku{\isacharunderscore}{\kern0pt}i}\ \isavar{E}\ \isavar{ar}\ \isavar{lv}\ \isavar{ante}{\isacharparenright}{\kern0pt}\ \isavar{c{\isacharprime}{\kern0pt}}{\isacharparenright}{\kern0pt}}%
}%
\SNIP{Hybrids-Paper-Statements:thm:rku-rn-wft+1-0}{%
\isakeywordONE{thm}\isamarkupfalse%
\ rku{\isacharunderscore}{\kern0pt}rn{\isacharunderscore}{\kern0pt}wft%
\isanewline%
}%
\SNIP{Hybrids-Paper-Statements:thm:rku-rn-wft+1-1}{%
\isa{{\isasymlbrakk}\isaconst{sri{\isacharunderscore}{\kern0pt}tab}\ \isavar{slt}\ \isavar{sR}\ \isavar{E}\ \isavar{ar}\ \isavar{lv}\ \isavar{ante}{\isacharsemicolon}{\kern0pt}\ \isaconst{wft}\ \isavar{t}{\isasymrbrakk}\ {\isasymLongrightarrow}\ \isaconst{rku{\isacharunderscore}{\kern0pt}ren}\ {\isacharparenleft}{\kern0pt}\isaconst{sri{\isacharunderscore}{\kern0pt}tab{\isachardot}{\kern0pt}rku{\isacharunderscore}{\kern0pt}i}\ \isavar{E}\ \isavar{ar}\ \isavar{lv}\ \isavar{ante}{\isacharparenright}{\kern0pt}\ \isavar{t}\ {\isacharequal}{\kern0pt}\ \isavar{t}}%
}%
\SNIP{Hybrids-Paper-Statements:thm:rkw-R-suc+1-0}{%
\isakeywordONE{thm}\isamarkupfalse%
\ rkw{\isacharunderscore}{\kern0pt}R{\isacharunderscore}{\kern0pt}suc%
\isanewline%
}%
\SNIP{Hybrids-Paper-Statements:thm:rkw-R-suc+1-1}{%
\isa{{\isasymlbrakk}\isaconst{sri{\isacharunderscore}{\kern0pt}tab}\ \isavar{slt}\ \isavar{sR}\ \isavar{E}\ \isavar{ar}\ \isavar{lv}\ \isavar{ante}{\isacharsemicolon}{\kern0pt}\ \isavar{P}\ {\isasymC}{\isasymlbrakk}\isavar{{\isasymGamma}}\ {\isasymturnstile}\ \isavar{m}\ \isactrlbold N{\isasymrbrakk}{\isacharsemicolon}{\kern0pt}\ \isavar{P}\ {\isasymC}{\isasymlbrakk}\isavar{{\isasymGamma}}\ {\isasymturnstile}\ \isavar{h}\ \isactrlbold {\isasymcdot}\ \isavar{m}\ \isactrlbold {\isasymcdot}\ {\isacharparenleft}{\kern0pt}\isactrlbold R\ \isactrlbold {\isasymcdot}\ \isavar{g}\ \isactrlbold {\isasymcdot}\ \isavar{h}\ \isactrlbold {\isasymcdot}\ \isavar{m}{\isacharparenright}{\kern0pt}\ \isactrlbold N{\isasymrbrakk}{\isacharsemicolon}{\kern0pt}\ \isaconst{wftx}\ \isavar{E}\ \isavar{g}{\isasymrbrakk}\ {\isasymLongrightarrow}\ \isaconst{sri{\isacharunderscore}{\kern0pt}tab{\isachardot}{\kern0pt}sri{\isacharunderscore}{\kern0pt}wrows}\ \isavar{E}\ \isavar{P}\ \isavar{{\isasymGamma}}\ {\isacharparenleft}{\kern0pt}\isactrlbold R\ \isactrlbold {\isasymcdot}\ \isavar{g}\ \isactrlbold {\isasymcdot}\ \isavar{h}\ \isactrlbold {\isasymcdot}\ {\isacharparenleft}{\kern0pt}\isactrlbold S\ \isavar{m}{\isacharparenright}{\kern0pt}\ \isactrlbold {\isacharequal}{\kern0pt}\ \isavar{h}\ \isactrlbold {\isasymcdot}\ \isavar{m}\ \isactrlbold {\isasymcdot}\ {\isacharparenleft}{\kern0pt}\isactrlbold R\ \isactrlbold {\isasymcdot}\ \isavar{g}\ \isactrlbold {\isasymcdot}\ \isavar{h}\ \isactrlbold {\isasymcdot}\ \isavar{m}{\isacharparenright}{\kern0pt}{\isacharparenright}{\kern0pt}}%
}%
\SNIP{Hybrids-Paper-Statements:thm:rkw-bot-TE+1-0}{%
\isakeywordONE{thm}\isamarkupfalse%
\ rkw{\isacharunderscore}{\kern0pt}bot{\isacharunderscore}{\kern0pt}TE%
\isanewline%
}%
\SNIP{Hybrids-Paper-Statements:thm:rkw-bot-TE+1-1}{%
\isa{{\isasymlbrakk}\isaconst{sri{\isacharunderscore}{\kern0pt}tab}\ \isavar{slt}\ \isavar{sR}\ \isavar{E}\ \isavar{ar}\ \isavar{lv}\ \isavar{ante}{\isacharsemicolon}{\kern0pt}\ \isavar{P}\ {\isasymC}{\isasymlbrakk}\isavar{{\isasymGamma}}\ {\isasymturnstile}\ \isactrlbold {\isasymbottom}\ \isactrlbold N{\isasymrbrakk}{\isacharsemicolon}{\kern0pt}\ \isaconst{wftx}\ \isavar{E}\ \isavar{p}{\isasymrbrakk}\ {\isasymLongrightarrow}\ \isaconst{sri{\isacharunderscore}{\kern0pt}tab{\isachardot}{\kern0pt}sri{\isacharunderscore}{\kern0pt}wrows}\ \isavar{E}\ \isavar{P}\ \isavar{{\isasymGamma}}\ \isavar{p}}%
}%
\SNIP{Hybrids-Paper-Statements:thm:rkw-conv+1-0}{%
\isakeywordONE{thm}\isamarkupfalse%
\ rkw{\isacharunderscore}{\kern0pt}conv%
\isanewline%
}%
\SNIP{Hybrids-Paper-Statements:thm:rkw-conv+1-1}{%
\isa{{\isasymlbrakk}\isaconst{sri{\isacharunderscore}{\kern0pt}tab}\ \isavar{slt}\ \isavar{sR}\ \isavar{E}\ \isavar{ar}\ \isavar{lv}\ \isavar{ante}{\isacharsemicolon}{\kern0pt}\ \isavar{P}\ {\isasymC}{\isasymlbrakk}\isavar{{\isasymGamma}}\ {\isasymturnstile}\ \isavar{c{\isacharprime}{\kern0pt}}{\isasymrbrakk}{\isacharsemicolon}{\kern0pt}\ \isaconst{hstepx}\ \isavar{E}\ \isavar{c}\ \isavar{c{\isacharprime}{\kern0pt}}{\isasymrbrakk}\ {\isasymLongrightarrow}\ \isaconst{sri{\isacharunderscore}{\kern0pt}tab{\isachardot}{\kern0pt}sri{\isacharunderscore}{\kern0pt}wrows}\ \isavar{E}\ \isavar{P}\ \isavar{{\isasymGamma}}\ \isavar{c}}%
}%
\SNIP{Hybrids-Paper-Statements:thm:rkw-convE+1-0}{%
\isakeywordONE{thm}\isamarkupfalse%
\ rkw{\isacharunderscore}{\kern0pt}convE%
\isanewline%
}%
\SNIP{Hybrids-Paper-Statements:thm:rkw-convE+1-1}{%
\isa{{\isasymlbrakk}\isaconst{sri{\isacharunderscore}{\kern0pt}tab}\ \isavar{slt}\ \isavar{sR}\ \isavar{E}\ \isavar{ar}\ \isavar{lv}\ \isavar{ante}{\isacharsemicolon}{\kern0pt}\ \isavar{P}\ {\isasymC}{\isasymlbrakk}\isavar{{\isasymGamma}}\ {\isasymturnstile}\ \isavar{c}{\isasymrbrakk}{\isacharsemicolon}{\kern0pt}\ \isaconst{hstepx}\ \isavar{E}\ \isavar{c}\ \isavar{c{\isacharprime}{\kern0pt}}{\isasymrbrakk}\ {\isasymLongrightarrow}\ \isaconst{sri{\isacharunderscore}{\kern0pt}tab{\isachardot}{\kern0pt}sri{\isacharunderscore}{\kern0pt}wrows}\ \isavar{E}\ \isavar{P}\ \isavar{{\isasymGamma}}\ \isavar{c{\isacharprime}{\kern0pt}}}%
}%
\SNIP{Hybrids-Paper-Statements:thm:rkw-conv-eq+1-0}{%
\isakeywordONE{thm}\isamarkupfalse%
\ rkw{\isacharunderscore}{\kern0pt}conv{\isacharunderscore}{\kern0pt}eq%
\isanewline%
}%
\SNIP{Hybrids-Paper-Statements:thm:rkw-conv-eq+1-1}{%
\isa{{\isasymlbrakk}\isaconst{sri{\isacharunderscore}{\kern0pt}tab}\ \isavar{slt}\ \isavar{sR}\ \isavar{E}\ \isavar{ar}\ \isavar{lv}\ \isavar{ante}{\isacharsemicolon}{\kern0pt}\ \isavar{P}\ {\isasymC}{\isasymlbrakk}\isavar{{\isasymGamma}}\ {\isasymturnstile}\ \isavar{c{\isacharprime}{\kern0pt}}\ \isactrlbold N{\isasymrbrakk}{\isacharsemicolon}{\kern0pt}\ \isaconst{hstepx}\ \isavar{E}\ \isavar{c}\ \isavar{c{\isacharprime}{\kern0pt}}{\isasymrbrakk}\ {\isasymLongrightarrow}\ \isaconst{sri{\isacharunderscore}{\kern0pt}tab{\isachardot}{\kern0pt}sri{\isacharunderscore}{\kern0pt}wrows}\ \isavar{E}\ \isavar{P}\ \isavar{{\isasymGamma}}\ {\isacharparenleft}{\kern0pt}\isavar{c}\ \isactrlbold {\isacharequal}{\kern0pt}\ \isavar{c{\isacharprime}{\kern0pt}}{\isacharparenright}{\kern0pt}}%
}%
\SNIP{Hybrids-Paper-Statements:thm:rkw-conv-negE+1-0}{%
\isakeywordONE{thm}\isamarkupfalse%
\ rkw{\isacharunderscore}{\kern0pt}conv{\isacharunderscore}{\kern0pt}negE%
\isanewline%
}%
\SNIP{Hybrids-Paper-Statements:thm:rkw-conv-negE+1-1}{%
\isa{{\isasymlbrakk}\isaconst{sri{\isacharunderscore}{\kern0pt}tab}\ \isavar{slt}\ \isavar{sR}\ \isavar{E}\ \isavar{ar}\ \isavar{lv}\ \isavar{ante}{\isacharsemicolon}{\kern0pt}\ \isavar{P}\ {\isasymC}{\isasymlbrakk}\isavar{{\isasymGamma}}\ {\isasymturnstile}\ \isactrlbold {\isasymnot}\isavar{c}{\isasymrbrakk}{\isacharsemicolon}{\kern0pt}\ \isaconst{hstepx}\ \isavar{E}\ \isavar{c}\ \isavar{c{\isacharprime}{\kern0pt}}{\isasymrbrakk}\ {\isasymLongrightarrow}\ \isaconst{sri{\isacharunderscore}{\kern0pt}tab{\isachardot}{\kern0pt}sri{\isacharunderscore}{\kern0pt}wrows}\ \isavar{E}\ \isavar{P}\ \isavar{{\isasymGamma}}\ {\isacharparenleft}{\kern0pt}\isactrlbold {\isasymnot}\isavar{c{\isacharprime}{\kern0pt}}{\isacharparenright}{\kern0pt}}%
}%
\SNIP{Hybrids-Paper-Statements:thm:rkw-disjI1+1-0}{%
\isakeywordONE{thm}\isamarkupfalse%
\ rkw{\isacharunderscore}{\kern0pt}disjI{\isadigit{1}}%
\isanewline%
}%
\SNIP{Hybrids-Paper-Statements:thm:rkw-disjI1+1-1}{%
\isa{{\isasymlbrakk}\isaconst{sri{\isacharunderscore}{\kern0pt}tab}\ \isavar{slt}\ \isavar{sR}\ \isavar{E}\ \isavar{ar}\ \isavar{lv}\ \isavar{ante}{\isacharsemicolon}{\kern0pt}\ \isavar{P}\ {\isasymC}{\isasymlbrakk}\isavar{{\isasymGamma}}\ {\isasymturnstile}\ \isavar{a}{\isasymrbrakk}{\isacharsemicolon}{\kern0pt}\ \isaconst{wftx}\ \isavar{E}\ \isavar{b}{\isasymrbrakk}\ {\isasymLongrightarrow}\ \isaconst{sri{\isacharunderscore}{\kern0pt}tab{\isachardot}{\kern0pt}sri{\isacharunderscore}{\kern0pt}wrows}\ \isavar{E}\ \isavar{P}\ \isavar{{\isasymGamma}}\ {\isacharparenleft}{\kern0pt}\isavar{a}\ \isactrlbold {\isasymor}\ \isavar{b}{\isacharparenright}{\kern0pt}}%
}%
\SNIP{Hybrids-Paper-Statements:thm:rkw-disjI2+1-0}{%
\isakeywordONE{thm}\isamarkupfalse%
\ rkw{\isacharunderscore}{\kern0pt}disjI{\isadigit{2}}%
\isanewline%
}%
\SNIP{Hybrids-Paper-Statements:thm:rkw-disjI2+1-1}{%
\isa{{\isasymlbrakk}\isaconst{sri{\isacharunderscore}{\kern0pt}tab}\ \isavar{slt}\ \isavar{sR}\ \isavar{E}\ \isavar{ar}\ \isavar{lv}\ \isavar{ante}{\isacharsemicolon}{\kern0pt}\ \isavar{P}\ {\isasymC}{\isasymlbrakk}\isavar{{\isasymGamma}}\ {\isasymturnstile}\ \isavar{b}{\isasymrbrakk}{\isacharsemicolon}{\kern0pt}\ \isaconst{wftx}\ \isavar{E}\ \isavar{a}{\isasymrbrakk}\ {\isasymLongrightarrow}\ \isaconst{sri{\isacharunderscore}{\kern0pt}tab{\isachardot}{\kern0pt}sri{\isacharunderscore}{\kern0pt}wrows}\ \isavar{E}\ \isavar{P}\ \isavar{{\isasymGamma}}\ {\isacharparenleft}{\kern0pt}\isavar{a}\ \isactrlbold {\isasymor}\ \isavar{b}{\isacharparenright}{\kern0pt}}%
}%
\SNIP{Hybrids-Paper-Statements:thm:rkw-eq-subs+1-0}{%
\isakeywordONE{thm}\isamarkupfalse%
\ rkw{\isacharunderscore}{\kern0pt}eq{\isacharunderscore}{\kern0pt}subs%
\isanewline%
}%
\SNIP{Hybrids-Paper-Statements:thm:rkw-eq-subs+1-1}{%
\isa{{\isasymlbrakk}\isaconst{sri{\isacharunderscore}{\kern0pt}tab}\ \isavar{slt}\ \isavar{sR}\ \isavar{E}\ \isavar{ar}\ \isavar{lv}\ \isavar{ante}{\isacharsemicolon}{\kern0pt}\ \isavar{P}\ {\isasymC}{\isasymlbrakk}\isavar{{\isasymGamma}}\ {\isasymturnstile}\ \isavar{a}\ \isactrlbold {\isacharequal}{\kern0pt}\ \isavar{b}{\isasymrbrakk}{\isacharsemicolon}{\kern0pt}\ \isavar{P}\ {\isasymC}{\isasymlbrakk}\isavar{{\isasymGamma}}\ {\isasymturnstile}\ {\isacharbrackleft}{\kern0pt}\isavar{i}{\isasymZpinj}\isavar{a}{\isacharbrackright}{\kern0pt}\isavar{p}{\isasymrbrakk}{\isacharsemicolon}{\kern0pt}\ \isaconst{wftx}\ \isavar{E}\ \isavar{p}{\isasymrbrakk}\ {\isasymLongrightarrow}\ \isaconst{sri{\isacharunderscore}{\kern0pt}tab{\isachardot}{\kern0pt}sri{\isacharunderscore}{\kern0pt}wrows}\ \isavar{E}\ \isavar{P}\ \isavar{{\isasymGamma}}\ {\isacharparenleft}{\kern0pt}{\isacharbrackleft}{\kern0pt}\isavar{i}{\isasymZpinj}\isavar{b}{\isacharbrackright}{\kern0pt}\isavar{p}{\isacharparenright}{\kern0pt}}%
}%
\SNIP{Hybrids-Paper-Statements:thm:rkw-hyp+1-0}{%
\isakeywordONE{thm}\isamarkupfalse%
\ rkw{\isacharunderscore}{\kern0pt}hyp%
\isanewline%
}%
\SNIP{Hybrids-Paper-Statements:thm:rkw-hyp+1-1}{%
\isa{{\isasymlbrakk}\isaconst{sri{\isacharunderscore}{\kern0pt}tab}\ \isavar{slt}\ \isavar{sR}\ \isavar{E}\ \isavar{ar}\ \isavar{lv}\ \isavar{ante}{\isacharsemicolon}{\kern0pt}\ \isaconst{wftx}\ \isavar{E}\ \isavar{c}{\isasymrbrakk}\ {\isasymLongrightarrow}\ \isaconst{sri{\isacharunderscore}{\kern0pt}tab{\isachardot}{\kern0pt}sri{\isacharunderscore}{\kern0pt}wrows}\ \isavar{E}\ \isavar{P}\ {\isacharparenleft}{\kern0pt}\isavar{c}\ {\isasymtriangleright}\ \isavar{{\isasymGamma}}{\isacharparenright}{\kern0pt}\ \isavar{c}}%
}%
\SNIP{Hybrids-Paper-Statements:thm:rkw-negE+1-0}{%
\isakeywordONE{thm}\isamarkupfalse%
\ rkw{\isacharunderscore}{\kern0pt}negE%
\isanewline%
}%
\SNIP{Hybrids-Paper-Statements:thm:rkw-negE+1-1}{%
\isa{{\isasymlbrakk}\isaconst{sri{\isacharunderscore}{\kern0pt}tab}\ \isavar{slt}\ \isavar{sR}\ \isavar{E}\ \isavar{ar}\ \isavar{lv}\ \isavar{ante}{\isacharsemicolon}{\kern0pt}\ \isavar{P}\ {\isasymC}{\isasymlbrakk}\isavar{{\isasymGamma}}\ {\isasymturnstile}\ \isactrlbold {\isasymnot}\isavar{a}{\isasymrbrakk}{\isacharsemicolon}{\kern0pt}\ \isavar{P}\ {\isasymC}{\isasymlbrakk}\isavar{{\isasymGamma}}\ {\isasymturnstile}\ \isavar{a}{\isasymrbrakk}{\isacharsemicolon}{\kern0pt}\ \isaconst{wftx}\ \isavar{E}\ \isavar{c}{\isasymrbrakk}\ {\isasymLongrightarrow}\ \isaconst{sri{\isacharunderscore}{\kern0pt}tab{\isachardot}{\kern0pt}sri{\isacharunderscore}{\kern0pt}wrows}\ \isavar{E}\ \isavar{P}\ \isavar{{\isasymGamma}}\ \isavar{c}}%
}%
\SNIP{Hybrids-Paper-Statements:thm:rkw-sub1+1-0}{%
\isakeywordONE{thm}\isamarkupfalse%
\ rkw{\isacharunderscore}{\kern0pt}sub{\isadigit{1}}%
\isanewline%
}%
\SNIP{Hybrids-Paper-Statements:thm:rkw-sub1+1-1}{%
\isa{{\isasymlbrakk}\isaconst{sri{\isacharunderscore}{\kern0pt}tab}\ \isavar{slt}\ \isavar{sR}\ \isavar{E}\ \isavar{ar}\ \isavar{lv}\ \isavar{ante}{\isacharsemicolon}{\kern0pt}\ \isavar{P}\ {\isasymC}{\isasymlbrakk}\isavar{{\isasymGamma}}\ {\isasymturnstile}\ \isavar{c}{\isasymrbrakk}{\isacharsemicolon}{\kern0pt}\ \isaconst{wfcW}\ {\isacharparenleft}{\kern0pt}\isaconst{wftx}\ \isavar{E}{\isacharparenright}{\kern0pt}\ \isavar{{\isasymGamma}}{\isacharsemicolon}{\kern0pt}\ \isaconst{wftx}\ \isavar{E}\ \isavar{c}{\isacharsemicolon}{\kern0pt}\ \isaconst{wftx}\ \isavar{E}\ \isavar{s}{\isasymrbrakk}\ {\isasymLongrightarrow}\ \isaconst{sri{\isacharunderscore}{\kern0pt}tab{\isachardot}{\kern0pt}sri{\isacharunderscore}{\kern0pt}wrows}\ \isavar{E}\ \isavar{P}\ {\isacharparenleft}{\kern0pt}{\isacharbrackleft}{\kern0pt}\isavar{v}{\isasymZpinj}\isavar{s}{\isacharbrackright}{\kern0pt}\isavar{{\isasymGamma}}{\isacharparenright}{\kern0pt}\ {\isacharparenleft}{\kern0pt}{\isacharbrackleft}{\kern0pt}\isavar{v}{\isasymZpinj}\isavar{s}{\isacharbrackright}{\kern0pt}\isavar{c}{\isacharparenright}{\kern0pt}}%
}%
\SNIP{Hybrids-Paper-Statements:thm:sri-EI+1-0}{%
\isakeywordONE{thm}\isamarkupfalse%
\ sri{\isacharunderscore}{\kern0pt}EI%
\isanewline%
}%
\SNIP{Hybrids-Paper-Statements:thm:sri-EI+1-1}{%
\isa{{\isasymlbrakk}\isaconst{sri{\isacharunderscore}{\kern0pt}tab}\ \isavar{slt}\ \isavar{sR}\ \isavar{E}\ \isavar{ar}\ \isavar{lv}\ \isavar{ante}{\isacharsemicolon}{\kern0pt}\ \isavar{k}\ {\isasymin}\ \isavar{E}{\isacharsemicolon}{\kern0pt}\ \isaconst{length}\ \isavar{ts}\ {\isacharequal}{\kern0pt}\ \isavar{ar}\ \isavar{k}{\isacharsemicolon}{\kern0pt}\ \isaconst{wftx}\ \isavar{E}\ {\isacharparenleft}{\kern0pt}\isaconst{sri{\isacharunderscore}{\kern0pt}F}\ \isavar{k}\ \isavar{ts}\ \isavar{b}{\isacharparenright}{\kern0pt}{\isacharsemicolon}{\kern0pt}\ \isavar{P}\ {\isasymC}{\isasymlbrakk}\isavar{{\isasymGamma}}\ {\isasymturnstile}\ \isaconst{sri{\isacharunderscore}{\kern0pt}F}\ \isavar{k}\ \isavar{ts}\ \isavar{b}{\isasymrbrakk}{\isacharsemicolon}{\kern0pt}\ \isavar{P}\ {\isasymC}{\isasymlbrakk}\isavar{{\isasymGamma}}\ {\isasymturnstile}\ \isavar{ante}\ \isavar{k}\ \isavar{ts}{\isasymrbrakk}{\isasymrbrakk}\ {\isasymLongrightarrow}\ \isaconst{sri{\isacharunderscore}{\kern0pt}tab{\isachardot}{\kern0pt}sri{\isacharunderscore}{\kern0pt}E}\ \isavar{E}\ \isavar{ar}\ \isavar{ante}\ \isavar{P}\ \isavar{{\isasymGamma}}\ \isavar{b}}%
}%
\SNIP{Hybrids-Paper-Statements:thm:sri-F-canon+1-0}{%
\isakeywordONE{thm}\isamarkupfalse%
\ sri{\isacharunderscore}{\kern0pt}F{\isacharunderscore}{\kern0pt}canon%
\isanewline%
}%
\SNIP{Hybrids-Paper-Statements:thm:sri-F-canon+1-1}{%
\isa{\isaconst{sri{\isacharunderscore}{\kern0pt}tab}\ \isavar{slt}\ \isavar{sR}\ \isavar{E}\ \isavar{ar}\ \isavar{lv}\ \isavar{ante}\ {\isasymLongrightarrow}\ \isaconst{sri{\isacharunderscore}{\kern0pt}F}\ \isavar{k}\ \isavar{ts}\ \isavar{b}\ {\isacharequal}{\kern0pt}\ \isaconst{kd{\isacharunderscore}{\kern0pt}canon}\ {\isacharparenleft}{\kern0pt}\isaconst{rkhI}\ \isavar{k}\ \isavar{ts}{\isacharparenright}{\kern0pt}\ \isactrlbold {\isasymcdot}\ \isavar{b}}%
}%
\SNIP{Hybrids-Paper-Statements:thm:sri-F-not-wft+1-0}{%
\isakeywordONE{thm}\isamarkupfalse%
\ sri{\isacharunderscore}{\kern0pt}F{\isacharunderscore}{\kern0pt}not{\isacharunderscore}{\kern0pt}wft%
\isanewline%
}%
\SNIP{Hybrids-Paper-Statements:thm:sri-F-not-wft+1-1}{%
\isa{{\isasymlbrakk}\isaconst{sri{\isacharunderscore}{\kern0pt}tab}\ \isavar{slt}\ \isavar{sR}\ \isavar{E}\ \isavar{ar}\ \isavar{lv}\ \isavar{ante}{\isacharsemicolon}{\kern0pt}\ \isavar{k}\ {\isasymin}\ \isavar{E}{\isasymrbrakk}\ {\isasymLongrightarrow}\ {\isasymnot}\ \isaconst{wft}\ {\isacharparenleft}{\kern0pt}\isaconst{sri{\isacharunderscore}{\kern0pt}F}\ \isavar{k}\ \isavar{ts}\ \isavar{b}{\isacharparenright}{\kern0pt}}%
}%
\SNIP{Hybrids-Paper-Statements:thm:sri-F-subf+1-0}{%
\isakeywordONE{thm}\isamarkupfalse%
\ sri{\isacharunderscore}{\kern0pt}F{\isacharunderscore}{\kern0pt}subf%
\isanewline%
}%
\SNIP{Hybrids-Paper-Statements:thm:sri-F-subf+1-1}{%
\isa{\isaconst{sri{\isacharunderscore}{\kern0pt}tab}\ \isavar{slt}\ \isavar{sR}\ \isavar{E}\ \isavar{ar}\ \isavar{lv}\ \isavar{ante}\ {\isasymLongrightarrow}\ \isavar{{\isasymsigma}}\ {\isasymdownharpoonleft}\ \isaconst{sri{\isacharunderscore}{\kern0pt}F}\ \isavar{k}\ \isavar{ts}\ \isavar{b}\ {\isacharequal}{\kern0pt}\ \isaconst{sri{\isacharunderscore}{\kern0pt}F}\ \isavar{k}\ {\isacharparenleft}{\kern0pt}\isaconst{map}\ {\isacharparenleft}{\kern0pt}{\isacharparenleft}{\kern0pt}{\isasymdownharpoonleft}{\isacharparenright}{\kern0pt}\ \isavar{{\isasymsigma}}{\isacharparenright}{\kern0pt}\ \isavar{ts}{\isacharparenright}{\kern0pt}\ {\isacharparenleft}{\kern0pt}\isavar{{\isasymsigma}}\ {\isasymdownharpoonleft}\ \isavar{b}{\isacharparenright}{\kern0pt}}%
}%
\SNIP{Hybrids-Paper-Statements:thm:sri-IBI+1-0}{%
\isakeywordONE{thm}\isamarkupfalse%
\ sri{\isacharunderscore}{\kern0pt}IBI%
\isanewline%
}%
\SNIP{Hybrids-Paper-Statements:thm:sri-IBI+1-1}{%
\isa{{\isasymlbrakk}\isaconst{sri{\isacharunderscore}{\kern0pt}tab}\ \isavar{slt}\ \isavar{sR}\ \isavar{E}\ \isavar{ar}\ \isavar{lv}\ \isavar{ante}{\isacharsemicolon}{\kern0pt}\ \isavar{k}\ {\isasymin}\ \isavar{E}{\isacharsemicolon}{\kern0pt}\ \isaconst{length}\ \isavar{ts}\ {\isacharequal}{\kern0pt}\ \isavar{ar}\ \isavar{k}{\isacharsemicolon}{\kern0pt}\ \isaconst{wftx}\ \isavar{E}\ {\isacharparenleft}{\kern0pt}\isaconst{sri{\isacharunderscore}{\kern0pt}F}\ \isavar{k}\ \isavar{ts}\ \isavar{b}{\isacharparenright}{\kern0pt}{\isacharsemicolon}{\kern0pt}\ {\isasymforall}\isabound{t}{\isasymin}\isaconst{set}\ \isavar{ts}{\isachardot}{\kern0pt}\ \isavar{P}\ {\isasymC}{\isasymlbrakk}\isavar{{\isasymGamma}}\ {\isasymturnstile}\ \isabound{t}\ \isactrlbold N{\isasymrbrakk}{\isacharsemicolon}{\kern0pt}\ {\isasymforall}\isabound{{\isasymphi}}{\isasymin}\isaconst{set}\ {\isacharparenleft}{\kern0pt}\isavar{bnd}\ \isavar{k}\ \isavar{ts}{\isacharparenright}{\kern0pt}{\isachardot}{\kern0pt}\ \isavar{P}\ {\isasymC}{\isasymlbrakk}\isavar{{\isasymGamma}}\ {\isasymturnstile}\ \isabound{{\isasymphi}}{\isasymrbrakk}{\isacharsemicolon}{\kern0pt}\ \isavar{P}\ {\isasymC}{\isasymlbrakk}\isavar{ante}\ \isavar{k}\ \isavar{ts}\ {\isasymtriangleright}\ \isavar{{\isasymGamma}}\ {\isasymturnstile}\ \isavar{b}{\isasymrbrakk}{\isasymrbrakk}\ {\isasymLongrightarrow}\ \isaconst{sri{\isacharunderscore}{\kern0pt}tab{\isachardot}{\kern0pt}sri{\isacharunderscore}{\kern0pt}IB}\ \isavar{E}\ \isavar{ar}\ \isavar{ante}\ \isavar{bnd}\ \isavar{P}\ \isavar{{\isasymGamma}}\ {\isacharparenleft}{\kern0pt}\isaconst{sri{\isacharunderscore}{\kern0pt}F}\ \isavar{k}\ \isavar{ts}\ \isavar{b}{\isacharparenright}{\kern0pt}}%
}%
\SNIP{Hybrids-Paper-Statements:thm:sri-II+1-0}{%
\isakeywordONE{thm}\isamarkupfalse%
\ sri{\isacharunderscore}{\kern0pt}II%
\isanewline%
}%
\SNIP{Hybrids-Paper-Statements:thm:sri-II+1-1}{%
\isa{{\isasymlbrakk}\isaconst{sri{\isacharunderscore}{\kern0pt}tab}\ \isavar{slt}\ \isavar{sR}\ \isavar{E}\ \isavar{ar}\ \isavar{lv}\ \isavar{ante}{\isacharsemicolon}{\kern0pt}\ \isavar{k}\ {\isasymin}\ \isavar{E}{\isacharsemicolon}{\kern0pt}\ \isaconst{length}\ \isavar{ts}\ {\isacharequal}{\kern0pt}\ \isavar{ar}\ \isavar{k}{\isacharsemicolon}{\kern0pt}\ \isaconst{wftx}\ \isavar{E}\ {\isacharparenleft}{\kern0pt}\isaconst{sri{\isacharunderscore}{\kern0pt}F}\ \isavar{k}\ \isavar{ts}\ \isavar{b}{\isacharparenright}{\kern0pt}{\isacharsemicolon}{\kern0pt}\ {\isasymforall}\isabound{t}{\isasymin}\isaconst{set}\ \isavar{ts}{\isachardot}{\kern0pt}\ \isavar{P}\ {\isasymC}{\isasymlbrakk}\isavar{{\isasymGamma}}\ {\isasymturnstile}\ \isabound{t}\ \isactrlbold N{\isasymrbrakk}{\isacharsemicolon}{\kern0pt}\ \isavar{P}\ {\isasymC}{\isasymlbrakk}\isavar{ante}\ \isavar{k}\ \isavar{ts}\ {\isasymtriangleright}\ \isavar{{\isasymGamma}}\ {\isasymturnstile}\ \isavar{b}{\isasymrbrakk}{\isasymrbrakk}\ {\isasymLongrightarrow}\ \isaconst{sri{\isacharunderscore}{\kern0pt}tab{\isachardot}{\kern0pt}sri{\isacharunderscore}{\kern0pt}I}\ \isavar{E}\ \isavar{ar}\ \isavar{ante}\ \isavar{P}\ \isavar{{\isasymGamma}}\ {\isacharparenleft}{\kern0pt}\isaconst{sri{\isacharunderscore}{\kern0pt}F}\ \isavar{k}\ \isavar{ts}\ \isavar{b}{\isacharparenright}{\kern0pt}}%
}%
\SNIP{Hybrids-Paper-Statements:thm:sri-I-IB+1-0}{%
\isakeywordONE{thm}\isamarkupfalse%
\ sri{\isacharunderscore}{\kern0pt}I{\isacharunderscore}{\kern0pt}IB%
\isanewline%
}%
\SNIP{Hybrids-Paper-Statements:thm:sri-I-IB+1-1}{%
\isa{\isaconst{sri{\isacharunderscore}{\kern0pt}tab}\ \isavar{slt}\ \isavar{sR}\ \isavar{E}\ \isavar{ar}\ \isavar{lv}\ \isavar{ante}\ {\isasymLongrightarrow}\ \isaconst{sri{\isacharunderscore}{\kern0pt}tab{\isachardot}{\kern0pt}sri{\isacharunderscore}{\kern0pt}I}\ \isavar{E}\ \isavar{ar}\ \isavar{ante}\ {\isacharequal}{\kern0pt}\ \isaconst{sri{\isacharunderscore}{\kern0pt}tab{\isachardot}{\kern0pt}sri{\isacharunderscore}{\kern0pt}IB}\ \isavar{E}\ \isavar{ar}\ \isavar{ante}\ {\isacharparenleft}{\kern0pt}{\isasymlambda}{\isacharunderscore}{\kern0pt}\ {\isacharunderscore}{\kern0pt}{\isachardot}{\kern0pt}\ {\isacharbrackleft}{\kern0pt}{\isacharbrackright}{\kern0pt}{\isacharparenright}{\kern0pt}}%
}%
\SNIP{Hybrids-Paper-Statements:thm:sri-ante-closed-num+1-0}{%
\isakeywordONE{thm}\isamarkupfalse%
\ sri{\isacharunderscore}{\kern0pt}ante{\isacharunderscore}{\kern0pt}closed{\isacharunderscore}{\kern0pt}num%
\isanewline%
}%
\SNIP{Hybrids-Paper-Statements:thm:sri-ante-closed-num+1-1}{%
\isa{{\isasymlbrakk}\isaconst{sri{\isacharunderscore}{\kern0pt}tab}\ \isavar{slt}\ \isavar{sR}\ \isavar{E}\ \isavar{ar}\ \isavar{lv}\ \isavar{ante}{\isacharsemicolon}{\kern0pt}\ \isavar{k}\ {\isasymin}\ \isavar{E}{\isacharsemicolon}{\kern0pt}\ \isaconst{length}\ \isavar{ns}\ {\isacharequal}{\kern0pt}\ \isavar{ar}\ \isavar{k}{\isasymrbrakk}\ {\isasymLongrightarrow}\ \isavar{{\isasymsigma}}\ {\isasymdownharpoonleft}\ \isavar{ante}\ \isavar{k}\ {\isacharparenleft}{\kern0pt}\isaconst{map}\ \isaconst{trm{\isacharunderscore}{\kern0pt}num}\ \isavar{ns}{\isacharparenright}{\kern0pt}\ {\isacharequal}{\kern0pt}\ \isavar{ante}\ \isavar{k}\ {\isacharparenleft}{\kern0pt}\isaconst{map}\ \isaconst{trm{\isacharunderscore}{\kern0pt}num}\ \isavar{ns}{\isacharparenright}{\kern0pt}}%
}%
\SNIP{Hybrids-Paper-Statements:thm:wftx-rk-F+1-0}{%
\isakeywordONE{thm}\isamarkupfalse%
\ wftx{\isacharunderscore}{\kern0pt}rk{\isacharunderscore}{\kern0pt}F%
\isanewline%
}%
\SNIP{Hybrids-Paper-Statements:thm:wftx-rk-F+1-1}{%
\isa{\isaconst{sri{\isacharunderscore}{\kern0pt}tab}\ \isavar{slt}\ \isavar{sR}\ \isavar{E}\ \isavar{ar}\ \isavar{lv}\ \isavar{ante}\ {\isasymLongrightarrow}\ \isaconst{wftx}\ \isavar{E}\ {\isacharparenleft}{\kern0pt}\isaconst{sri{\isacharunderscore}{\kern0pt}F}\ \isavar{k}\ \isavar{ts}\ \isavar{b}{\isacharparenright}{\kern0pt}\ {\isacharequal}{\kern0pt}\ {\isacharparenleft}{\kern0pt}\isaconst{wftx}\ \isavar{E}\ {\isacharparenleft}{\kern0pt}\isaconst{sri{\isacharunderscore}{\kern0pt}c}\ \isavar{k}{\isacharparenright}{\kern0pt}\ {\isasymand}\ {\isacharparenleft}{\kern0pt}{\isasymforall}\isabound{t}{\isasymin}\isaconst{set}\ \isavar{ts}{\isachardot}{\kern0pt}\ \isaconst{wftx}\ \isavar{E}\ \isabound{t}{\isacharparenright}{\kern0pt}\ {\isasymand}\ \isaconst{wftx}\ \isavar{E}\ \isavar{b}{\isacharparenright}{\kern0pt}}%
}%
\SNIP{Hybrids-Paper-Statements:thm:wftx-rk-c+1-0}{%
\isakeywordONE{thm}\isamarkupfalse%
\ wftx{\isacharunderscore}{\kern0pt}rk{\isacharunderscore}{\kern0pt}c%
\isanewline%
}%
\SNIP{Hybrids-Paper-Statements:thm:wftx-rk-c+1-1}{%
\isa{{\isasymlbrakk}\isaconst{sri{\isacharunderscore}{\kern0pt}tab}\ \isavar{slt}\ \isavar{sR}\ \isavar{E}\ \isavar{ar}\ \isavar{lv}\ \isavar{ante}{\isacharsemicolon}{\kern0pt}\ \isavar{k}\ {\isasymin}\ \isavar{E}{\isasymrbrakk}\ {\isasymLongrightarrow}\ \isaconst{wftx}\ \isavar{E}\ {\isacharparenleft}{\kern0pt}\isaconst{sri{\isacharunderscore}{\kern0pt}c}\ \isavar{k}{\isacharparenright}{\kern0pt}}%
}%
\SNIP{Hybrids-Paper-Statements:thm:E-code+2-0}{%
\isakeywordONE{thm}\isamarkupfalse%
\ E{\isacharunderscore}{\kern0pt}code%
\isanewline%
}%
\SNIP{Hybrids-Paper-Statements:thm:E-code+2-1}{%
\isa{{\isasymlbrakk}\isaconst{sri{\isacharunderscore}{\kern0pt}tab}\ \isavar{slt}\ \isavar{sR}\ \isavar{E}\ \isavar{ar}\ \isavar{lv}\ \isavar{ante}{\isacharsemicolon}{\kern0pt}\ \isavar{k}\ {\isasymin}\ \isavar{E}{\isasymrbrakk}\ {\isasymLongrightarrow}\ {\isadigit{1}}{\isadigit{0}}\ {\isasymle}\ \isavar{k}}%
}%
\SNIP{Hybrids-Paper-Statements:thm:sri-gd-app0+2-0}{%
\isakeywordONE{thm}\isamarkupfalse%
\ sri{\isacharunderscore}{\kern0pt}gd{\isacharunderscore}{\kern0pt}app{\isadigit{0}}%
\isanewline%
}%
\SNIP{Hybrids-Paper-Statements:thm:sri-gd-app0+2-1}{%
\isa{{\isasymlbrakk}\isaconst{sri{\isacharunderscore}{\kern0pt}tab}\ \isavar{slt}\ \isavar{sR}\ \isavar{E}\ \isavar{ar}\ \isavar{lv}\ \isavar{ante}{\isacharsemicolon}{\kern0pt}\ \isaconst{sri{\isacharunderscore}{\kern0pt}gd}\ \isavar{slt}\ \isavar{sR}\ \isavar{E}\ \isavar{rk}\ \isavar{ar}\ \isavar{r{\isadigit{0}}{\isachardot}{\kern0pt}{\isadigit{0}}}\ \isavar{{\isasymbeta}}\ {\isacharbraceleft}{\kern0pt}{\isacharbraceright}{\kern0pt}\ {\isacharbraceleft}{\kern0pt}{\isacharbraceright}{\kern0pt}\ {\isacharparenleft}{\kern0pt}\isavar{t}\ \isactrlbold {\isasymcdot}\ \isavar{u}{\isacharparenright}{\kern0pt}{\isacharsemicolon}{\kern0pt}\ {\isasymlbrakk}\isaconst{sri{\isacharunderscore}{\kern0pt}gd}\ \isavar{slt}\ \isavar{sR}\ \isavar{E}\ \isavar{rk}\ \isavar{ar}\ \isavar{r{\isadigit{0}}{\isachardot}{\kern0pt}{\isadigit{0}}}\ \isavar{{\isasymbeta}}\ {\isacharbraceleft}{\kern0pt}{\isacharbraceright}{\kern0pt}\ {\isacharbraceleft}{\kern0pt}{\isacharbraceright}{\kern0pt}\ \isavar{t}{\isacharsemicolon}{\kern0pt}\ \isaconst{sri{\isacharunderscore}{\kern0pt}gd}\ \isavar{slt}\ \isavar{sR}\ \isavar{E}\ \isavar{rk}\ \isavar{ar}\ \isavar{r{\isadigit{0}}{\isachardot}{\kern0pt}{\isadigit{0}}}\ \isavar{{\isasymbeta}}\ {\isacharbraceleft}{\kern0pt}{\isacharbraceright}{\kern0pt}\ {\isacharbraceleft}{\kern0pt}{\isacharbraceright}{\kern0pt}\ \isavar{u}{\isasymrbrakk}\ {\isasymLongrightarrow}\ \isavar{thesis}{\isacharsemicolon}{\kern0pt}\ {\isasymAnd}\isabound{b}{\isachardot}{\kern0pt}\ {\isasymlbrakk}\isavar{t}\ {\isacharequal}{\kern0pt}\ \isactrlbold A{\isacharsemicolon}{\kern0pt}\ \isavar{u}\ {\isacharequal}{\kern0pt}\ \isactrlbold {\isasymlambda}\isabound{b}{\isacharsemicolon}{\kern0pt}\ \isaconst{sri{\isacharunderscore}{\kern0pt}gd}\ \isavar{slt}\ \isavar{sR}\ \isavar{E}\ \isavar{rk}\ \isavar{ar}\ \isavar{r{\isadigit{0}}{\isachardot}{\kern0pt}{\isadigit{0}}}\ \isavar{{\isasymbeta}}\ {\isacharbraceleft}{\kern0pt}{\isadigit{0}}{\isacharbraceright}{\kern0pt}\ {\isacharbraceleft}{\kern0pt}{\isacharbraceright}{\kern0pt}\ \isabound{b}{\isasymrbrakk}\ {\isasymLongrightarrow}\ \isavar{thesis}{\isacharsemicolon}{\kern0pt}\ {\isasymAnd}\isabound{b}\ \isabound{k}{\isachardot}{\kern0pt}\ {\isasymlbrakk}\isavar{t}\ {\isacharequal}{\kern0pt}\ \isactrlbold {\isasymlambda}\isabound{b}{\isacharsemicolon}{\kern0pt}\ \isavar{u}\ {\isacharequal}{\kern0pt}\ \isactrlbold n\isabound{k}{\isacharsemicolon}{\kern0pt}\ \isaconst{sri{\isacharunderscore}{\kern0pt}gd}\ \isavar{slt}\ \isavar{sR}\ \isavar{E}\ \isavar{rk}\ \isavar{ar}\ \isavar{r{\isadigit{0}}{\isachardot}{\kern0pt}{\isadigit{0}}}\ \isavar{{\isasymbeta}}\ {\isacharbraceleft}{\kern0pt}{\isadigit{0}}{\isacharbraceright}{\kern0pt}\ {\isacharbraceleft}{\kern0pt}{\isacharbraceright}{\kern0pt}\ \isabound{b}{\isasymrbrakk}\ {\isasymLongrightarrow}\ \isavar{thesis}{\isacharsemicolon}{\kern0pt}\ {\isasymAnd}\isabound{j}\ \isabound{k}{\isachardot}{\kern0pt}\ {\isasymlbrakk}\isavar{t}\ {\isacharequal}{\kern0pt}\ \isaconst{trmOpr}\ \isabound{j}\ {\isadigit{0}}\ {\isacharbrackleft}{\kern0pt}{\isacharbrackright}{\kern0pt}{\isacharsemicolon}{\kern0pt}\ \isabound{j}\ {\isasymin}\ \isavar{E}{\isacharsemicolon}{\kern0pt}\ \isavar{rk}\ \isabound{j}\ {\isacharequal}{\kern0pt}\ \isavar{r{\isadigit{0}}{\isachardot}{\kern0pt}{\isadigit{0}}}{\isacharsemicolon}{\kern0pt}\ {\isadigit{0}}\ {\isacharless}{\kern0pt}\ \isavar{ar}\ \isabound{j}{\isacharsemicolon}{\kern0pt}\ \isavar{u}\ {\isacharequal}{\kern0pt}\ \isactrlbold n\isabound{k}{\isacharsemicolon}{\kern0pt}\ \isavar{slt}\ \isavar{r{\isadigit{0}}{\isachardot}{\kern0pt}{\isadigit{0}}}\ \isabound{k}\ \isavar{{\isasymbeta}}{\isasymrbrakk}\ {\isasymLongrightarrow}\ \isavar{thesis}{\isasymrbrakk}\ {\isasymLongrightarrow}\ \isavar{thesis}}%
}%
\SNIP{Hybrids-Paper-Statements:thm:sri-gd-bsub+2-0}{%
\isakeywordONE{thm}\isamarkupfalse%
\ sri{\isacharunderscore}{\kern0pt}gd{\isacharunderscore}{\kern0pt}bsub%
\isanewline%
}%
\SNIP{Hybrids-Paper-Statements:thm:sri-gd-bsub+2-1}{%
\isa{{\isasymlbrakk}\isaconst{sri{\isacharunderscore}{\kern0pt}tab}\ \isavar{slt}\ \isavar{sR}\ \isavar{E}\ \isavar{ar}\ \isavar{lv}\ \isavar{ante}{\isacharsemicolon}{\kern0pt}\ \isaconst{sri{\isacharunderscore}{\kern0pt}gd}\ \isavar{slt}\ \isavar{sR}\ \isavar{E}\ \isavar{rk}\ \isavar{ar}\ \isavar{r{\isadigit{0}}{\isachardot}{\kern0pt}{\isadigit{0}}}\ \isavar{{\isasymbeta}}\ {\isacharbraceleft}{\kern0pt}{\isacharbraceright}{\kern0pt}\ {\isacharbraceleft}{\kern0pt}{\isacharbraceright}{\kern0pt}\ \isavar{b}{\isacharsemicolon}{\kern0pt}\ \isaconst{sri{\isacharunderscore}{\kern0pt}gd}\ \isavar{slt}\ \isavar{sR}\ \isavar{E}\ \isavar{rk}\ \isavar{ar}\ \isavar{r{\isadigit{0}}{\isachardot}{\kern0pt}{\isadigit{0}}}\ \isavar{{\isasymbeta}}\ {\isacharbraceleft}{\kern0pt}{\isacharbraceright}{\kern0pt}\ {\isacharbraceleft}{\kern0pt}{\isacharbraceright}{\kern0pt}\ \isavar{u}{\isasymrbrakk}\ {\isasymLongrightarrow}\ \isaconst{sri{\isacharunderscore}{\kern0pt}gd}\ \isavar{slt}\ \isavar{sR}\ \isavar{E}\ \isavar{rk}\ \isavar{ar}\ \isavar{r{\isadigit{0}}{\isachardot}{\kern0pt}{\isadigit{0}}}\ \isavar{{\isasymbeta}}\ {\isacharbraceleft}{\kern0pt}{\isacharbraceright}{\kern0pt}\ {\isacharbraceleft}{\kern0pt}{\isacharbraceright}{\kern0pt}\ {\isacharparenleft}{\kern0pt}\isaconst{bsub}\ \isavar{u}\ \isavar{b}{\isacharparenright}{\kern0pt}}%
}%
\SNIP{Hybrids-Paper-Statements:thm:sri-gd-c-inv+2-0}{%
\isakeywordONE{thm}\isamarkupfalse%
\ sri{\isacharunderscore}{\kern0pt}gd{\isacharunderscore}{\kern0pt}c{\isacharunderscore}{\kern0pt}inv%
\isanewline%
}%
\SNIP{Hybrids-Paper-Statements:thm:sri-gd-c-inv+2-1}{%
\isa{{\isasymlbrakk}\isaconst{sri{\isacharunderscore}{\kern0pt}tab}\ \isavar{slt}\ \isavar{sR}\ \isavar{E}\ \isavar{ar}\ \isavar{lv}\ \isavar{ante}{\isacharsemicolon}{\kern0pt}\ \isaconst{sri{\isacharunderscore}{\kern0pt}gd}\ \isavar{slt}\ \isavar{sR}\ \isavar{E}\ \isavar{rk}\ \isavar{ar}\ \isavar{r{\isadigit{0}}{\isachardot}{\kern0pt}{\isadigit{0}}}\ \isavar{{\isasymbeta}}\ \isavar{N}\ \isavar{M}\ {\isacharparenleft}{\kern0pt}\isaconst{trmOpr}\ \isavar{k}\ {\isadigit{0}}\ {\isacharbrackleft}{\kern0pt}{\isacharbrackright}{\kern0pt}{\isacharparenright}{\kern0pt}{\isacharsemicolon}{\kern0pt}\ \isavar{k}\ {\isasymin}\ \isavar{E}{\isasymrbrakk}\ {\isasymLongrightarrow}\ \isavar{rk}\ \isavar{k}\ {\isacharless}{\kern0pt}\ \isavar{r{\isadigit{0}}{\isachardot}{\kern0pt}{\isadigit{0}}}}%
}%
\SNIP{Hybrids-Paper-Statements:thm:sri-gd-inst+2-0}{%
\isakeywordONE{thm}\isamarkupfalse%
\ sri{\isacharunderscore}{\kern0pt}gd{\isacharunderscore}{\kern0pt}inst%
\isanewline%
}%
\SNIP{Hybrids-Paper-Statements:thm:sri-gd-inst+2-1}{%
\isa{{\isasymlbrakk}\isaconst{sri{\isacharunderscore}{\kern0pt}tab}\ \isavar{slt}\ \isavar{sR}\ \isavar{E}\ \isavar{ar}\ \isavar{lv}\ \isavar{ante}{\isacharsemicolon}{\kern0pt}\ \isaconst{sri{\isacharunderscore}{\kern0pt}gd}\ \isavar{slt}\ \isavar{sR}\ \isavar{E}\ \isavar{rk}\ \isavar{ar}\ \isavar{r{\isadigit{0}}{\isachardot}{\kern0pt}{\isadigit{0}}}\ \isavar{{\isasymbeta}}\ {\isacharbraceleft}{\kern0pt}{\isadigit{0}}{\isacharbraceright}{\kern0pt}\ {\isacharbraceleft}{\kern0pt}{\isacharbraceright}{\kern0pt}\ \isavar{b}{\isasymrbrakk}\ {\isasymLongrightarrow}\ \isaconst{sri{\isacharunderscore}{\kern0pt}gd}\ \isavar{slt}\ \isavar{sR}\ \isavar{E}\ \isavar{rk}\ \isavar{ar}\ \isavar{r{\isadigit{0}}{\isachardot}{\kern0pt}{\isadigit{0}}}\ \isavar{{\isasymbeta}}\ {\isacharbraceleft}{\kern0pt}{\isacharbraceright}{\kern0pt}\ {\isacharbraceleft}{\kern0pt}{\isacharbraceright}{\kern0pt}\ {\isacharparenleft}{\kern0pt}\isaconst{bsub}\ {\isacharparenleft}{\kern0pt}\isactrlbold n\isavar{k}{\isacharparenright}{\kern0pt}\ \isavar{b}{\isacharparenright}{\kern0pt}}%
}%
\SNIP{Hybrids-Paper-Statements:thm:sri-gd-num+2-0}{%
\isakeywordONE{thm}\isamarkupfalse%
\ sri{\isacharunderscore}{\kern0pt}gd{\isacharunderscore}{\kern0pt}num%
\isanewline%
}%
\SNIP{Hybrids-Paper-Statements:thm:sri-gd-num+2-1}{%
\isa{\isaconst{sri{\isacharunderscore}{\kern0pt}tab}\ \isavar{slt}\ \isavar{sR}\ \isavar{E}\ \isavar{ar}\ \isavar{lv}\ \isavar{ante}\ {\isasymLongrightarrow}\ \isaconst{sri{\isacharunderscore}{\kern0pt}gd}\ \isavar{slt}\ \isavar{sR}\ \isavar{E}\ \isavar{rk}\ \isavar{ar}\ \isavar{r{\isadigit{0}}{\isachardot}{\kern0pt}{\isadigit{0}}}\ \isavar{{\isasymbeta}}\ \isavar{N}\ \isavar{M}\ {\isacharparenleft}{\kern0pt}\isactrlbold n\isavar{k}{\isacharparenright}{\kern0pt}}%
}%
\SNIP{Hybrids-Paper-Statements:thm:sri-gd-or0+2-0}{%
\isakeywordONE{thm}\isamarkupfalse%
\ sri{\isacharunderscore}{\kern0pt}gd{\isacharunderscore}{\kern0pt}or{\isadigit{0}}%
\isanewline%
}%
\SNIP{Hybrids-Paper-Statements:thm:sri-gd-or0+2-1}{%
\isa{{\isasymlbrakk}\isaconst{sri{\isacharunderscore}{\kern0pt}tab}\ \isavar{slt}\ \isavar{sR}\ \isavar{E}\ \isavar{ar}\ \isavar{lv}\ \isavar{ante}{\isacharsemicolon}{\kern0pt}\ \isaconst{sri{\isacharunderscore}{\kern0pt}gd}\ \isavar{slt}\ \isavar{sR}\ \isavar{E}\ \isavar{rk}\ \isavar{ar}\ \isavar{r{\isadigit{0}}{\isachardot}{\kern0pt}{\isadigit{0}}}\ \isavar{{\isasymbeta}}\ {\isacharbraceleft}{\kern0pt}{\isacharbraceright}{\kern0pt}\ {\isacharbraceleft}{\kern0pt}{\isacharbraceright}{\kern0pt}\ {\isacharparenleft}{\kern0pt}\isavar{a}\ \isactrlbold {\isasymor}\ \isavar{b}{\isacharparenright}{\kern0pt}{\isasymrbrakk}\ {\isasymLongrightarrow}\ \isaconst{sri{\isacharunderscore}{\kern0pt}gd}\ \isavar{slt}\ \isavar{sR}\ \isavar{E}\ \isavar{rk}\ \isavar{ar}\ \isavar{r{\isadigit{0}}{\isachardot}{\kern0pt}{\isadigit{0}}}\ \isavar{{\isasymbeta}}\ {\isacharbraceleft}{\kern0pt}{\isacharbraceright}{\kern0pt}\ {\isacharbraceleft}{\kern0pt}{\isacharbraceright}{\kern0pt}\ \isavar{a}\ {\isasymand}\ {\isacharparenleft}{\kern0pt}\isaconst{sri{\isacharunderscore}{\kern0pt}gd}\ \isavar{slt}\ \isavar{sR}\ \isavar{E}\ \isavar{rk}\ \isavar{ar}\ \isavar{r{\isadigit{0}}{\isachardot}{\kern0pt}{\isadigit{0}}}\ \isavar{{\isasymbeta}}\ {\isacharbraceleft}{\kern0pt}{\isacharbraceright}{\kern0pt}\ {\isacharbraceleft}{\kern0pt}{\isacharbraceright}{\kern0pt}\ \isavar{b}\ {\isasymor}\ {\isacharparenleft}{\kern0pt}{\isasymexists}\isabound{k}{\isachardot}{\kern0pt}\ \isavar{a}\ {\isacharequal}{\kern0pt}\ \isactrlbold {\isasymnot}\isavar{sR}\ \isavar{r{\isadigit{0}}{\isachardot}{\kern0pt}{\isadigit{0}}}\ \isactrlbold {\isasymcdot}\ {\isacharparenleft}{\kern0pt}\isactrlbold n\isabound{k}{\isacharparenright}{\kern0pt}\ \isactrlbold {\isasymcdot}\ {\isacharparenleft}{\kern0pt}\isactrlbold n\isavar{{\isasymbeta}}{\isacharparenright}{\kern0pt}\ {\isasymand}\ {\isasymnot}\ \isavar{slt}\ \isavar{r{\isadigit{0}}{\isachardot}{\kern0pt}{\isadigit{0}}}\ \isabound{k}\ \isavar{{\isasymbeta}}{\isacharparenright}{\kern0pt}\ {\isasymor}\ {\isacharparenleft}{\kern0pt}{\isasymexists}\isabound{m}\ \isabound{k}{\isachardot}{\kern0pt}\ \isavar{a}\ {\isacharequal}{\kern0pt}\ \isactrlbold {\isasymnot}\isactrlbold n\isabound{m}\ \isactrlbold {\isacharequal}{\kern0pt}\ \isactrlbold n\isabound{k}\ {\isasymand}\ \isabound{m}\ {\isasymnoteq}\ \isabound{k}{\isacharparenright}{\kern0pt}{\isacharparenright}{\kern0pt}}%
}%
\SNIP{Hybrids-Paper-Statements:thm:sri-gd-subst+2-0}{%
\isakeywordONE{thm}\isamarkupfalse%
\ sri{\isacharunderscore}{\kern0pt}gd{\isacharunderscore}{\kern0pt}subst%
\isanewline%
}%
\SNIP{Hybrids-Paper-Statements:thm:sri-gd-subst+2-1}{%
\isa{{\isasymlbrakk}\isaconst{sri{\isacharunderscore}{\kern0pt}tab}\ \isavar{slt}\ \isavar{sR}\ \isavar{E}\ \isavar{ar}\ \isavar{lv}\ \isavar{ante}{\isacharsemicolon}{\kern0pt}\ \isaconst{sri{\isacharunderscore}{\kern0pt}gd}\ \isavar{slt}\ \isavar{sR}\ \isavar{E}\ \isavar{rk}\ \isavar{ar}\ \isavar{r{\isadigit{0}}{\isachardot}{\kern0pt}{\isadigit{0}}}\ \isavar{{\isasymbeta}}\ \isavar{N}\ \isavar{M}\ \isavar{t}{\isacharsemicolon}{\kern0pt}\ \isavar{M}\ {\isasymsubseteq}\ \isavar{N}{\isacharsemicolon}{\kern0pt}\ \isaconst{sri{\isacharunderscore}{\kern0pt}sc}\ \isavar{slt}\ \isavar{sR}\ \isavar{E}\ \isavar{rk}\ \isavar{ar}\ \isavar{r{\isadigit{0}}{\isachardot}{\kern0pt}{\isadigit{0}}}\ \isavar{{\isasymbeta}}\ \isavar{N}\ \isavar{M}\ \isavar{f}\ \isavar{N{\isacharprime}{\kern0pt}}\ \isavar{M{\isacharprime}{\kern0pt}}{\isasymrbrakk}\ {\isasymLongrightarrow}\ \isaconst{sri{\isacharunderscore}{\kern0pt}gd}\ \isavar{slt}\ \isavar{sR}\ \isavar{E}\ \isavar{rk}\ \isavar{ar}\ \isavar{r{\isadigit{0}}{\isachardot}{\kern0pt}{\isadigit{0}}}\ \isavar{{\isasymbeta}}\ \isavar{N{\isacharprime}{\kern0pt}}\ \isavar{M{\isacharprime}{\kern0pt}}\ {\isacharparenleft}{\kern0pt}\isavar{f}\ {\isasymdownharpoonleft}\ \isavar{t}{\isacharparenright}{\kern0pt}}%
}%
\SNIP{Hybrids-Paper-Statements:context:sri-tab-lv+1-0}{%
\isakeywordONE{context}\isamarkupfalse%
\ sri{\isacharunderscore}{\kern0pt}tab{\isacharunderscore}{\kern0pt}lv%
}%
\SNIP{Hybrids-Paper-Statements:thm:ante-lv+1-0}{%
\isakeywordONE{thm}\isamarkupfalse%
\ ante{\isacharunderscore}{\kern0pt}lv%
\isanewline%
}%
\SNIP{Hybrids-Paper-Statements:thm:ante-lv+1-1}{%
\isa{{\isasymlbrakk}\isaconst{sri{\isacharunderscore}{\kern0pt}tab{\isacharunderscore}{\kern0pt}lv}\ \isavar{slt}\ \isavar{sR}\ \isavar{E}\ \isavar{ar}\ \isavar{lv}\ \isavar{ante}{\isacharsemicolon}{\kern0pt}\ \isavar{k}\ {\isasymin}\ \isavar{E}{\isacharsemicolon}{\kern0pt}\ \isaconst{length}\ \isavar{ts}\ {\isacharequal}{\kern0pt}\ \isavar{ar}\ \isavar{k}{\isacharsemicolon}{\kern0pt}\ {\isasymforall}\isabound{t}{\isasymin}\isaconst{set}\ \isavar{ts}{\isachardot}{\kern0pt}\ \isaconst{sri{\isacharunderscore}{\kern0pt}ok}\ \isavar{E}\ {\isacharparenleft}{\kern0pt}{\isasymlambda}\isabound{j}{\isachardot}{\kern0pt}\ \isavar{lv}\ \isabound{j}\ {\isacharless}{\kern0pt}\ \isavar{lv}\ \isavar{k}{\isacharparenright}{\kern0pt}\ \isabound{t}{\isasymrbrakk}\ {\isasymLongrightarrow}\ \isaconst{sri{\isacharunderscore}{\kern0pt}ok}\ \isavar{E}\ {\isacharparenleft}{\kern0pt}{\isasymlambda}\isabound{j}{\isachardot}{\kern0pt}\ \isavar{lv}\ \isabound{j}\ {\isacharless}{\kern0pt}\ \isavar{lv}\ \isavar{k}{\isacharparenright}{\kern0pt}\ {\isacharparenleft}{\kern0pt}\isavar{ante}\ \isavar{k}\ \isavar{ts}{\isacharparenright}{\kern0pt}}%
}%
\SNIP{Hybrids-Paper-Statements:thm:rku-Tk-lv+1-0}{%
\isakeywordONE{thm}\isamarkupfalse%
\ rku{\isacharunderscore}{\kern0pt}Tk{\isacharunderscore}{\kern0pt}lv%
\isanewline%
}%
\SNIP{Hybrids-Paper-Statements:thm:rku-Tk-lv+1-1}{%
\isa{{\isasymlbrakk}\isaconst{sri{\isacharunderscore}{\kern0pt}tab{\isacharunderscore}{\kern0pt}lv}\ \isavar{slt}\ \isavar{sR}\ \isavar{E}\ \isavar{ar}\ \isavar{lv}\ \isavar{ante}{\isacharsemicolon}{\kern0pt}\ \isavar{k}\ {\isasymin}\ \isavar{E}{\isasymrbrakk}\ {\isasymLongrightarrow}\ \isaconst{sri{\isacharunderscore}{\kern0pt}ok}\ \isavar{E}\ {\isacharparenleft}{\kern0pt}{\isasymlambda}\isabound{j}{\isachardot}{\kern0pt}\ \isavar{lv}\ \isabound{j}\ {\isacharless}{\kern0pt}\ \isavar{lv}\ \isavar{k}{\isacharparenright}{\kern0pt}\ {\isacharparenleft}{\kern0pt}\isaconst{sri{\isacharunderscore}{\kern0pt}tab{\isachardot}{\kern0pt}rku{\isacharunderscore}{\kern0pt}Tk}\ \isavar{ar}\ \isavar{ante}\ \isavar{k}{\isacharparenright}{\kern0pt}}%
}%
\SNIP{Hybrids-Paper-Statements:thm:rku-emb-ante+1-0}{%
\isakeywordONE{thm}\isamarkupfalse%
\ rku{\isacharunderscore}{\kern0pt}emb{\isacharunderscore}{\kern0pt}ante%
\isanewline%
}%
\SNIP{Hybrids-Paper-Statements:thm:rku-emb-ante+1-1}{%
\isa{{\isasymlbrakk}\isaconst{sri{\isacharunderscore}{\kern0pt}tab{\isacharunderscore}{\kern0pt}lv}\ \isavar{slt}\ \isavar{sR}\ \isavar{E}\ \isavar{ar}\ \isavar{lv}\ \isavar{ante}{\isacharsemicolon}{\kern0pt}\ \isavar{k}\ {\isasymin}\ \isavar{E}{\isacharsemicolon}{\kern0pt}\ \isaconst{length}\ \isavar{ts}\ {\isacharequal}{\kern0pt}\ \isavar{ar}\ \isavar{k}{\isasymrbrakk}\ {\isasymLongrightarrow}\ \isaconst{rku{\isacharunderscore}{\kern0pt}ren}\ {\isacharparenleft}{\kern0pt}\isaconst{sri{\isacharunderscore}{\kern0pt}tab{\isachardot}{\kern0pt}rku{\isacharunderscore}{\kern0pt}i}\ \isavar{E}\ \isavar{ar}\ \isavar{lv}\ \isavar{ante}{\isacharparenright}{\kern0pt}\ {\isacharparenleft}{\kern0pt}\isavar{ante}\ \isavar{k}\ \isavar{ts}{\isacharparenright}{\kern0pt}\ {\isacharequal}{\kern0pt}\ \isaconst{rku{\isacharunderscore}{\kern0pt}ante}\ {\isacharparenleft}{\kern0pt}\isaconst{sri{\isacharunderscore}{\kern0pt}tab{\isachardot}{\kern0pt}rku{\isacharunderscore}{\kern0pt}i}\ \isavar{E}\ \isavar{ar}\ \isavar{lv}\ \isavar{ante}\ \isavar{k}{\isacharparenright}{\kern0pt}\ {\isacharparenleft}{\kern0pt}\isaconst{map}\ {\isacharparenleft}{\kern0pt}\isaconst{rku{\isacharunderscore}{\kern0pt}ren}\ {\isacharparenleft}{\kern0pt}\isaconst{sri{\isacharunderscore}{\kern0pt}tab{\isachardot}{\kern0pt}rku{\isacharunderscore}{\kern0pt}i}\ \isavar{E}\ \isavar{ar}\ \isavar{lv}\ \isavar{ante}{\isacharparenright}{\kern0pt}{\isacharparenright}{\kern0pt}\ \isavar{ts}{\isacharparenright}{\kern0pt}}%
}%
\SNIP{Hybrids-Paper-Statements:thm:rku-good-i+1-0}{%
\isakeywordONE{thm}\isamarkupfalse%
\ rku{\isacharunderscore}{\kern0pt}good{\isacharunderscore}{\kern0pt}i%
\isanewline%
}%
\SNIP{Hybrids-Paper-Statements:thm:rku-good-i+1-1}{%
\isa{{\isasymlbrakk}\isaconst{sri{\isacharunderscore}{\kern0pt}tab{\isacharunderscore}{\kern0pt}lv}\ \isavar{slt}\ \isavar{sR}\ \isavar{E}\ \isavar{ar}\ \isavar{lv}\ \isavar{ante}{\isacharsemicolon}{\kern0pt}\ \isavar{k}\ {\isasymin}\ \isavar{E}{\isasymrbrakk}\ {\isasymLongrightarrow}\ \isaconst{rku{\isacharunderscore}{\kern0pt}good}\ {\isacharparenleft}{\kern0pt}\isaconst{sri{\isacharunderscore}{\kern0pt}tab{\isachardot}{\kern0pt}rku{\isacharunderscore}{\kern0pt}i}\ \isavar{E}\ \isavar{ar}\ \isavar{lv}\ \isavar{ante}\ \isavar{k}{\isacharparenright}{\kern0pt}}%
}%
\SNIP{Hybrids-Paper-Statements:thm:rku-iL-stab+1-0}{%
\isakeywordONE{thm}\isamarkupfalse%
\ rku{\isacharunderscore}{\kern0pt}iL{\isacharunderscore}{\kern0pt}stab%
\isanewline%
}%
\SNIP{Hybrids-Paper-Statements:thm:rku-iL-stab+1-1}{%
\isa{{\isasymlbrakk}\isaconst{sri{\isacharunderscore}{\kern0pt}tab{\isacharunderscore}{\kern0pt}lv}\ \isavar{slt}\ \isavar{sR}\ \isavar{E}\ \isavar{ar}\ \isavar{lv}\ \isavar{ante}{\isacharsemicolon}{\kern0pt}\ \isavar{k}\ {\isasymin}\ \isavar{E}{\isacharsemicolon}{\kern0pt}\ \isavar{lv}\ \isavar{k}\ {\isacharless}{\kern0pt}\ \isavar{l}{\isasymrbrakk}\ {\isasymLongrightarrow}\ \isaconst{sri{\isacharunderscore}{\kern0pt}tab{\isachardot}{\kern0pt}rku{\isacharunderscore}{\kern0pt}iL}\ \isavar{E}\ \isavar{ar}\ \isavar{lv}\ \isavar{ante}\ \isavar{l}\ \isavar{k}\ {\isacharequal}{\kern0pt}\ \isaconst{sri{\isacharunderscore}{\kern0pt}tab{\isachardot}{\kern0pt}rku{\isacharunderscore}{\kern0pt}i}\ \isavar{E}\ \isavar{ar}\ \isavar{lv}\ \isavar{ante}\ \isavar{k}}%
}%
\SNIP{Hybrids-Paper-Statements:thm:rku-i-E+1-0}{%
\isakeywordONE{thm}\isamarkupfalse%
\ rku{\isacharunderscore}{\kern0pt}i{\isacharunderscore}{\kern0pt}E%
\isanewline%
}%
\SNIP{Hybrids-Paper-Statements:thm:rku-i-E+1-1}{%
\isa{{\isasymlbrakk}\isaconst{sri{\isacharunderscore}{\kern0pt}tab{\isacharunderscore}{\kern0pt}lv}\ \isavar{slt}\ \isavar{sR}\ \isavar{E}\ \isavar{ar}\ \isavar{lv}\ \isavar{ante}{\isacharsemicolon}{\kern0pt}\ \isavar{k}\ {\isasymin}\ \isavar{E}{\isasymrbrakk}\ {\isasymLongrightarrow}\ \isaconst{sri{\isacharunderscore}{\kern0pt}tab{\isachardot}{\kern0pt}rku{\isacharunderscore}{\kern0pt}i}\ \isavar{E}\ \isavar{ar}\ \isavar{lv}\ \isavar{ante}\ \isavar{k}\ {\isasymin}\ \isaconst{rku{\isacharunderscore}{\kern0pt}E}\isasep\isanewline%
}%
\SNIP{Hybrids-Paper-Statements:thm:rku-i-E+1-2}{%
{\isasymlbrakk}\isaconst{sri{\isacharunderscore}{\kern0pt}tab{\isacharunderscore}{\kern0pt}lv}\ \isavar{slt}\ \isavar{sR}\ \isavar{E}\ \isavar{ar}\ \isavar{lv}\ \isavar{ante}{\isacharsemicolon}{\kern0pt}\ \isavar{k}\ {\isasymin}\ \isavar{E}{\isasymrbrakk}\ {\isasymLongrightarrow}\ \isaconst{rku{\isacharunderscore}{\kern0pt}T}\ {\isacharparenleft}{\kern0pt}\isaconst{sri{\isacharunderscore}{\kern0pt}tab{\isachardot}{\kern0pt}rku{\isacharunderscore}{\kern0pt}i}\ \isavar{E}\ \isavar{ar}\ \isavar{lv}\ \isavar{ante}\ \isavar{k}{\isacharparenright}{\kern0pt}\ {\isacharequal}{\kern0pt}\ \isaconst{rku{\isacharunderscore}{\kern0pt}ren}\ {\isacharparenleft}{\kern0pt}\isaconst{sri{\isacharunderscore}{\kern0pt}tab{\isachardot}{\kern0pt}rku{\isacharunderscore}{\kern0pt}i}\ \isavar{E}\ \isavar{ar}\ \isavar{lv}\ \isavar{ante}{\isacharparenright}{\kern0pt}\ {\isacharparenleft}{\kern0pt}\isaconst{sri{\isacharunderscore}{\kern0pt}tab{\isachardot}{\kern0pt}rku{\isacharunderscore}{\kern0pt}Tk}\ \isavar{ar}\ \isavar{ante}\ \isavar{k}{\isacharparenright}{\kern0pt}\isasep\isanewline%
}%
\SNIP{Hybrids-Paper-Statements:thm:rku-i-E+1-3}{%
{\isasymlbrakk}\isaconst{sri{\isacharunderscore}{\kern0pt}tab{\isacharunderscore}{\kern0pt}lv}\ \isavar{slt}\ \isavar{sR}\ \isavar{E}\ \isavar{ar}\ \isavar{lv}\ \isavar{ante}{\isacharsemicolon}{\kern0pt}\ \isavar{k}\ {\isasymin}\ \isavar{E}{\isasymrbrakk}\ {\isasymLongrightarrow}\ \isaconst{rku{\isacharunderscore}{\kern0pt}ar}\ {\isacharparenleft}{\kern0pt}\isaconst{sri{\isacharunderscore}{\kern0pt}tab{\isachardot}{\kern0pt}rku{\isacharunderscore}{\kern0pt}i}\ \isavar{E}\ \isavar{ar}\ \isavar{lv}\ \isavar{ante}\ \isavar{k}{\isacharparenright}{\kern0pt}\ {\isacharequal}{\kern0pt}\ \isavar{ar}\ \isavar{k}\isasep\isanewline%
}%
\SNIP{Hybrids-Paper-Statements:thm:rku-i-E+1-4}{%
{\isasymlbrakk}\isaconst{sri{\isacharunderscore}{\kern0pt}tab{\isacharunderscore}{\kern0pt}lv}\ \isavar{slt}\ \isavar{sR}\ \isavar{E}\ \isavar{ar}\ \isavar{lv}\ \isavar{ante}{\isacharsemicolon}{\kern0pt}\ \isavar{k}\ {\isasymin}\ \isavar{E}{\isasymrbrakk}\ {\isasymLongrightarrow}\ \isaconst{rku{\isacharunderscore}{\kern0pt}lv}\ {\isacharparenleft}{\kern0pt}\isaconst{sri{\isacharunderscore}{\kern0pt}tab{\isachardot}{\kern0pt}rku{\isacharunderscore}{\kern0pt}i}\ \isavar{E}\ \isavar{ar}\ \isavar{lv}\ \isavar{ante}\ \isavar{k}{\isacharparenright}{\kern0pt}\ {\isacharequal}{\kern0pt}\ \isavar{lv}\ \isavar{k}}%
}%
\SNIP{Hybrids-Paper-Statements:thm:rku-i-eq+1-0}{%
\isakeywordONE{thm}\isamarkupfalse%
\ rku{\isacharunderscore}{\kern0pt}i{\isacharunderscore}{\kern0pt}eq%
\isanewline%
}%
\SNIP{Hybrids-Paper-Statements:thm:rku-i-eq+1-1}{%
\isa{{\isasymlbrakk}\isaconst{sri{\isacharunderscore}{\kern0pt}tab{\isacharunderscore}{\kern0pt}lv}\ \isavar{slt}\ \isavar{sR}\ \isavar{E}\ \isavar{ar}\ \isavar{lv}\ \isavar{ante}{\isacharsemicolon}{\kern0pt}\ \isavar{k}\ {\isasymin}\ \isavar{E}{\isasymrbrakk}\ {\isasymLongrightarrow}\ \isaconst{sri{\isacharunderscore}{\kern0pt}tab{\isachardot}{\kern0pt}rku{\isacharunderscore}{\kern0pt}i}\ \isavar{E}\ \isavar{ar}\ \isavar{lv}\ \isavar{ante}\ \isavar{k}\ {\isacharequal}{\kern0pt}\ {\isadigit{1}}{\isadigit{0}}{\isadigit{0}}{\isadigit{0}}\ {\isacharplus}{\kern0pt}\ \isaconst{ctriple}\ {\isasymlbrace}\isaconst{rku{\isacharunderscore}{\kern0pt}ren}\ {\isacharparenleft}{\kern0pt}\isaconst{sri{\isacharunderscore}{\kern0pt}tab{\isachardot}{\kern0pt}rku{\isacharunderscore}{\kern0pt}i}\ \isavar{E}\ \isavar{ar}\ \isavar{lv}\ \isavar{ante}{\isacharparenright}{\kern0pt}\ {\isacharparenleft}{\kern0pt}\isaconst{sri{\isacharunderscore}{\kern0pt}tab{\isachardot}{\kern0pt}rku{\isacharunderscore}{\kern0pt}Tk}\ \isavar{ar}\ \isavar{ante}\ \isavar{k}{\isacharparenright}{\kern0pt}{\isasymrbrace}\ {\isacharparenleft}{\kern0pt}\isavar{ar}\ \isavar{k}{\isacharparenright}{\kern0pt}\ {\isasymlangle}\isavar{lv}\ \isavar{k}{\isacharcomma}{\kern0pt}\isavar{k}{\isasymrangle}}%
}%
\SNIP{Hybrids-Paper-Statements:thm:rku-rn-hstepx+1-0}{%
\isakeywordONE{thm}\isamarkupfalse%
\ rku{\isacharunderscore}{\kern0pt}rn{\isacharunderscore}{\kern0pt}hstepx%
\isanewline%
}%
\SNIP{Hybrids-Paper-Statements:thm:rku-rn-hstepx+1-1}{%
\isa{{\isasymlbrakk}\isaconst{sri{\isacharunderscore}{\kern0pt}tab{\isacharunderscore}{\kern0pt}lv}\ \isavar{slt}\ \isavar{sR}\ \isavar{E}\ \isavar{ar}\ \isavar{lv}\ \isavar{ante}{\isacharsemicolon}{\kern0pt}\ \isaconst{hstepx}\ \isavar{E}\ \isavar{c}\ \isavar{c{\isacharprime}{\kern0pt}}{\isasymrbrakk}\ {\isasymLongrightarrow}\ \isaconst{hstepx}\ \isaconst{rku{\isacharunderscore}{\kern0pt}E}\ {\isacharparenleft}{\kern0pt}\isaconst{rku{\isacharunderscore}{\kern0pt}ren}\ {\isacharparenleft}{\kern0pt}\isaconst{sri{\isacharunderscore}{\kern0pt}tab{\isachardot}{\kern0pt}rku{\isacharunderscore}{\kern0pt}i}\ \isavar{E}\ \isavar{ar}\ \isavar{lv}\ \isavar{ante}{\isacharparenright}{\kern0pt}\ \isavar{c}{\isacharparenright}{\kern0pt}\ {\isacharparenleft}{\kern0pt}\isaconst{rku{\isacharunderscore}{\kern0pt}ren}\ {\isacharparenleft}{\kern0pt}\isaconst{sri{\isacharunderscore}{\kern0pt}tab{\isachardot}{\kern0pt}rku{\isacharunderscore}{\kern0pt}i}\ \isavar{E}\ \isavar{ar}\ \isavar{lv}\ \isavar{ante}{\isacharparenright}{\kern0pt}\ \isavar{c{\isacharprime}{\kern0pt}}{\isacharparenright}{\kern0pt}}%
}%
\SNIP{Hybrids-Paper-Statements:thm:rku-rn-ok+1-0}{%
\isakeywordONE{thm}\isamarkupfalse%
\ rku{\isacharunderscore}{\kern0pt}rn{\isacharunderscore}{\kern0pt}ok%
\isanewline%
}%
\SNIP{Hybrids-Paper-Statements:thm:rku-rn-ok+1-1}{%
\isa{{\isasymlbrakk}\isaconst{sri{\isacharunderscore}{\kern0pt}tab{\isacharunderscore}{\kern0pt}lv}\ \isavar{slt}\ \isavar{sR}\ \isavar{E}\ \isavar{ar}\ \isavar{lv}\ \isavar{ante}{\isacharsemicolon}{\kern0pt}\ \isaconst{wftx}\ \isavar{E}\ \isavar{t}{\isacharsemicolon}{\kern0pt}\ \isaconst{sri{\isacharunderscore}{\kern0pt}ok}\ \isavar{E}\ {\isacharparenleft}{\kern0pt}{\isasymlambda}\isabound{j}{\isachardot}{\kern0pt}\ \isavar{lv}\ \isabound{j}\ {\isacharless}{\kern0pt}\ \isavar{L}{\isacharparenright}{\kern0pt}\ \isavar{t}{\isasymrbrakk}\ {\isasymLongrightarrow}\ \isaconst{sri{\isacharunderscore}{\kern0pt}ok}\ \isaconst{rku{\isacharunderscore}{\kern0pt}E}\ {\isacharparenleft}{\kern0pt}{\isasymlambda}\isabound{j}{\isachardot}{\kern0pt}\ \isaconst{rku{\isacharunderscore}{\kern0pt}lv}\ \isabound{j}\ {\isacharless}{\kern0pt}\ \isavar{L}{\isacharparenright}{\kern0pt}\ {\isacharparenleft}{\kern0pt}\isaconst{rku{\isacharunderscore}{\kern0pt}ren}\ {\isacharparenleft}{\kern0pt}\isaconst{sri{\isacharunderscore}{\kern0pt}tab{\isachardot}{\kern0pt}rku{\isacharunderscore}{\kern0pt}i}\ \isavar{E}\ \isavar{ar}\ \isavar{lv}\ \isavar{ante}{\isacharparenright}{\kern0pt}\ \isavar{t}{\isacharparenright}{\kern0pt}}%
}%
\SNIP{Hybrids-Paper-Statements:thm:rku-rn-wfcW+1-0}{%
\isakeywordONE{thm}\isamarkupfalse%
\ rku{\isacharunderscore}{\kern0pt}rn{\isacharunderscore}{\kern0pt}wfcW%
\isanewline%
}%
\SNIP{Hybrids-Paper-Statements:thm:rku-rn-wfcW+1-1}{%
\isa{{\isasymlbrakk}\isaconst{sri{\isacharunderscore}{\kern0pt}tab{\isacharunderscore}{\kern0pt}lv}\ \isavar{slt}\ \isavar{sR}\ \isavar{E}\ \isavar{ar}\ \isavar{lv}\ \isavar{ante}{\isacharsemicolon}{\kern0pt}\ \isaconst{wfcW}\ {\isacharparenleft}{\kern0pt}\isaconst{wftx}\ \isavar{E}{\isacharparenright}{\kern0pt}\ \isavar{{\isasymGamma}}{\isasymrbrakk}\ {\isasymLongrightarrow}\ \isaconst{wfcW}\ {\isacharparenleft}{\kern0pt}\isaconst{wftx}\ \isaconst{rku{\isacharunderscore}{\kern0pt}E}{\isacharparenright}{\kern0pt}\ {\isacharparenleft}{\kern0pt}\isaconst{rku{\isacharunderscore}{\kern0pt}ren}\ {\isacharparenleft}{\kern0pt}\isaconst{sri{\isacharunderscore}{\kern0pt}tab{\isachardot}{\kern0pt}rku{\isacharunderscore}{\kern0pt}i}\ \isavar{E}\ \isavar{ar}\ \isavar{lv}\ \isavar{ante}{\isacharparenright}{\kern0pt}\ {\isacharbar}{\kern0pt}{\isacharbackquote}{\kern0pt}{\isacharbar}{\kern0pt}\ \isavar{{\isasymGamma}}{\isacharparenright}{\kern0pt}}%
}%
\SNIP{Hybrids-Paper-Statements:thm:rku-rn-wftx+1-0}{%
\isakeywordONE{thm}\isamarkupfalse%
\ rku{\isacharunderscore}{\kern0pt}rn{\isacharunderscore}{\kern0pt}wftx%
\isanewline%
}%
\SNIP{Hybrids-Paper-Statements:thm:rku-rn-wftx+1-1}{%
\isa{{\isasymlbrakk}\isaconst{sri{\isacharunderscore}{\kern0pt}tab{\isacharunderscore}{\kern0pt}lv}\ \isavar{slt}\ \isavar{sR}\ \isavar{E}\ \isavar{ar}\ \isavar{lv}\ \isavar{ante}{\isacharsemicolon}{\kern0pt}\ \isaconst{wftx}\ \isavar{E}\ \isavar{t}{\isasymrbrakk}\ {\isasymLongrightarrow}\ \isaconst{wftx}\ \isaconst{rku{\isacharunderscore}{\kern0pt}E}\ {\isacharparenleft}{\kern0pt}\isaconst{rku{\isacharunderscore}{\kern0pt}ren}\ {\isacharparenleft}{\kern0pt}\isaconst{sri{\isacharunderscore}{\kern0pt}tab{\isachardot}{\kern0pt}rku{\isacharunderscore}{\kern0pt}i}\ \isavar{E}\ \isavar{ar}\ \isavar{lv}\ \isavar{ante}{\isacharparenright}{\kern0pt}\ \isavar{t}{\isacharparenright}{\kern0pt}}%
}%
\SNIP{Hybrids-Paper-Statements:thm:rku-sim-E+1-0}{%
\isakeywordONE{thm}\isamarkupfalse%
\ rku{\isacharunderscore}{\kern0pt}sim{\isacharunderscore}{\kern0pt}E%
\isanewline%
}%
\SNIP{Hybrids-Paper-Statements:thm:rku-sim-E+1-1}{%
\isa{{\isasymlbrakk}\isaconst{sri{\isacharunderscore}{\kern0pt}tab{\isacharunderscore}{\kern0pt}lv}\ \isavar{slt}\ \isavar{sR}\ \isavar{E}\ \isavar{ar}\ \isavar{lv}\ \isavar{ante}{\isacharsemicolon}{\kern0pt}\ \isaconst{sri{\isacharunderscore}{\kern0pt}tab{\isachardot}{\kern0pt}sri{\isacharunderscore}{\kern0pt}E}\ \isavar{E}\ \isavar{ar}\ \isavar{ante}\ \isavar{P}\ \isavar{{\isasymGamma}}\ \isavar{c}{\isasymrbrakk}\ {\isasymLongrightarrow}\ \isaconst{sri{\isacharunderscore}{\kern0pt}tab{\isachardot}{\kern0pt}sri{\isacharunderscore}{\kern0pt}E}\ \isaconst{rku{\isacharunderscore}{\kern0pt}E}\ \isaconst{rku{\isacharunderscore}{\kern0pt}ar}\ \isaconst{rku{\isacharunderscore}{\kern0pt}ante}\ {\isacharparenleft}{\kern0pt}\isaconst{sri{\isacharunderscore}{\kern0pt}tab{\isachardot}{\kern0pt}rku{\isacharunderscore}{\kern0pt}rnP}\ \isavar{E}\ \isavar{ar}\ \isavar{lv}\ \isavar{ante}\ \isavar{P}{\isacharparenright}{\kern0pt}\ {\isacharparenleft}{\kern0pt}\isaconst{rku{\isacharunderscore}{\kern0pt}ren}\ {\isacharparenleft}{\kern0pt}\isaconst{sri{\isacharunderscore}{\kern0pt}tab{\isachardot}{\kern0pt}rku{\isacharunderscore}{\kern0pt}i}\ \isavar{E}\ \isavar{ar}\ \isavar{lv}\ \isavar{ante}{\isacharparenright}{\kern0pt}\ {\isacharbar}{\kern0pt}{\isacharbackquote}{\kern0pt}{\isacharbar}{\kern0pt}\ \isavar{{\isasymGamma}}{\isacharparenright}{\kern0pt}\ {\isacharparenleft}{\kern0pt}\isaconst{rku{\isacharunderscore}{\kern0pt}ren}\ {\isacharparenleft}{\kern0pt}\isaconst{sri{\isacharunderscore}{\kern0pt}tab{\isachardot}{\kern0pt}rku{\isacharunderscore}{\kern0pt}i}\ \isavar{E}\ \isavar{ar}\ \isavar{lv}\ \isavar{ante}{\isacharparenright}{\kern0pt}\ \isavar{c}{\isacharparenright}{\kern0pt}}%
}%
\SNIP{Hybrids-Paper-Statements:thm:rku-sim-ent+1-0}{%
\isakeywordONE{thm}\isamarkupfalse%
\ rku{\isacharunderscore}{\kern0pt}sim{\isacharunderscore}{\kern0pt}ent%
\isanewline%
}%
\SNIP{Hybrids-Paper-Statements:thm:rku-sim-ent+1-1}{%
\isa{{\isasymlbrakk}\isaconst{sri{\isacharunderscore}{\kern0pt}tab{\isacharunderscore}{\kern0pt}lv}\ \isavar{slt}\ \isavar{sR}\ \isavar{E}\ \isavar{ar}\ \isavar{lv}\ \isavar{ante}{\isacharsemicolon}{\kern0pt}\ \isaconst{prf{\isacharunderscore}{\kern0pt}derives{\isachardot}{\kern0pt}entails}\ {\isacharparenleft}{\kern0pt}\isaconst{sri{\isacharunderscore}{\kern0pt}host{\isachardot}{\kern0pt}sri{\isacharunderscore}{\kern0pt}derives}\ \isavar{E}\ \isavar{ar}\ \isavar{ante}\ \isaconst{sri{\isacharunderscore}{\kern0pt}noX}\ {\isacharparenleft}{\kern0pt}{\isasymlambda}{\isacharunderscore}{\kern0pt}\ {\isacharunderscore}{\kern0pt}{\isachardot}{\kern0pt}\ {\isacharbrackleft}{\kern0pt}{\isacharbrackright}{\kern0pt}{\isacharparenright}{\kern0pt}{\isacharparenright}{\kern0pt}\ \isavar{{\isasymGamma}}\ \isavar{c}{\isasymrbrakk}\ {\isasymLongrightarrow}\ \isaconst{prf{\isacharunderscore}{\kern0pt}derives{\isachardot}{\kern0pt}entails}\ {\isacharparenleft}{\kern0pt}\isaconst{sri{\isacharunderscore}{\kern0pt}host{\isachardot}{\kern0pt}sri{\isacharunderscore}{\kern0pt}derives}\ \isaconst{rku{\isacharunderscore}{\kern0pt}E}\ \isaconst{rku{\isacharunderscore}{\kern0pt}ar}\ \isaconst{rku{\isacharunderscore}{\kern0pt}ante}\ \isaconst{sri{\isacharunderscore}{\kern0pt}noX}\ {\isacharparenleft}{\kern0pt}{\isasymlambda}{\isacharunderscore}{\kern0pt}\ {\isacharunderscore}{\kern0pt}{\isachardot}{\kern0pt}\ {\isacharbrackleft}{\kern0pt}{\isacharbrackright}{\kern0pt}{\isacharparenright}{\kern0pt}{\isacharparenright}{\kern0pt}\ {\isacharparenleft}{\kern0pt}\isaconst{rku{\isacharunderscore}{\kern0pt}ren}\ {\isacharparenleft}{\kern0pt}\isaconst{sri{\isacharunderscore}{\kern0pt}tab{\isachardot}{\kern0pt}rku{\isacharunderscore}{\kern0pt}i}\ \isavar{E}\ \isavar{ar}\ \isavar{lv}\ \isavar{ante}{\isacharparenright}{\kern0pt}\ {\isacharbar}{\kern0pt}{\isacharbackquote}{\kern0pt}{\isacharbar}{\kern0pt}\ \isavar{{\isasymGamma}}{\isacharparenright}{\kern0pt}\ {\isacharparenleft}{\kern0pt}\isaconst{rku{\isacharunderscore}{\kern0pt}ren}\ {\isacharparenleft}{\kern0pt}\isaconst{sri{\isacharunderscore}{\kern0pt}tab{\isachardot}{\kern0pt}rku{\isacharunderscore}{\kern0pt}i}\ \isavar{E}\ \isavar{ar}\ \isavar{lv}\ \isavar{ante}{\isacharparenright}{\kern0pt}\ \isavar{c}{\isacharparenright}{\kern0pt}}%
}%
\SNIP{Hybrids-Paper-Statements:thm:rku-sim-nind+1-0}{%
\isakeywordONE{thm}\isamarkupfalse%
\ rku{\isacharunderscore}{\kern0pt}sim{\isacharunderscore}{\kern0pt}nind%
\isanewline%
}%
\SNIP{Hybrids-Paper-Statements:thm:rku-sim-nind+1-1}{%
\isa{{\isasymlbrakk}\isaconst{sri{\isacharunderscore}{\kern0pt}tab{\isacharunderscore}{\kern0pt}lv}\ \isavar{slt}\ \isavar{sR}\ \isavar{E}\ \isavar{ar}\ \isavar{lv}\ \isavar{ante}{\isacharsemicolon}{\kern0pt}\ \isaconst{sri{\isacharunderscore}{\kern0pt}tab{\isachardot}{\kern0pt}sri{\isacharunderscore}{\kern0pt}nind}\ \isavar{E}\ \isavar{P}\ \isavar{{\isasymGamma}}\ \isavar{c}{\isasymrbrakk}\ {\isasymLongrightarrow}\ \isaconst{sri{\isacharunderscore}{\kern0pt}tab{\isachardot}{\kern0pt}sri{\isacharunderscore}{\kern0pt}nind}\ \isaconst{rku{\isacharunderscore}{\kern0pt}E}\ {\isacharparenleft}{\kern0pt}\isaconst{sri{\isacharunderscore}{\kern0pt}tab{\isachardot}{\kern0pt}rku{\isacharunderscore}{\kern0pt}rnP}\ \isavar{E}\ \isavar{ar}\ \isavar{lv}\ \isavar{ante}\ \isavar{P}{\isacharparenright}{\kern0pt}\ {\isacharparenleft}{\kern0pt}\isaconst{rku{\isacharunderscore}{\kern0pt}ren}\ {\isacharparenleft}{\kern0pt}\isaconst{sri{\isacharunderscore}{\kern0pt}tab{\isachardot}{\kern0pt}rku{\isacharunderscore}{\kern0pt}i}\ \isavar{E}\ \isavar{ar}\ \isavar{lv}\ \isavar{ante}{\isacharparenright}{\kern0pt}\ {\isacharbar}{\kern0pt}{\isacharbackquote}{\kern0pt}{\isacharbar}{\kern0pt}\ \isavar{{\isasymGamma}}{\isacharparenright}{\kern0pt}\ {\isacharparenleft}{\kern0pt}\isaconst{rku{\isacharunderscore}{\kern0pt}ren}\ {\isacharparenleft}{\kern0pt}\isaconst{sri{\isacharunderscore}{\kern0pt}tab{\isachardot}{\kern0pt}rku{\isacharunderscore}{\kern0pt}i}\ \isavar{E}\ \isavar{ar}\ \isavar{lv}\ \isavar{ante}{\isacharparenright}{\kern0pt}\ \isavar{c}{\isacharparenright}{\kern0pt}}%
}%
\SNIP{Hybrids-Paper-Statements:thm:rku-sim-rga+1-0}{%
\isakeywordONE{thm}\isamarkupfalse%
\ rku{\isacharunderscore}{\kern0pt}sim{\isacharunderscore}{\kern0pt}rga%
\isanewline%
}%
\SNIP{Hybrids-Paper-Statements:thm:rku-sim-rga+1-1}{%
\isa{{\isasymlbrakk}\isaconst{sri{\isacharunderscore}{\kern0pt}tab{\isacharunderscore}{\kern0pt}lv}\ \isavar{slt}\ \isavar{sR}\ \isavar{E}\ \isavar{ar}\ \isavar{lv}\ \isavar{ante}{\isacharsemicolon}{\kern0pt}\ \isavar{P}\ {\isasymD}{\isasymlbrakk}\isavar{{\isasymGamma}}\ {\isasymturnstile}\ \isavar{c}{\isasymrbrakk}{\isasymrbrakk}\ {\isasymLongrightarrow}\ \isaconst{sri{\isacharunderscore}{\kern0pt}tab{\isachardot}{\kern0pt}rku{\isacharunderscore}{\kern0pt}rnP}\ \isavar{E}\ \isavar{ar}\ \isavar{lv}\ \isavar{ante}\ \isavar{P}\ {\isasymD}{\isasymlbrakk}\isaconst{rku{\isacharunderscore}{\kern0pt}ren}\ {\isacharparenleft}{\kern0pt}\isaconst{sri{\isacharunderscore}{\kern0pt}tab{\isachardot}{\kern0pt}rku{\isacharunderscore}{\kern0pt}i}\ \isavar{E}\ \isavar{ar}\ \isavar{lv}\ \isavar{ante}{\isacharparenright}{\kern0pt}\ {\isacharbar}{\kern0pt}{\isacharbackquote}{\kern0pt}{\isacharbar}{\kern0pt}\ \isavar{{\isasymGamma}}\ {\isasymturnstile}\ \isaconst{rku{\isacharunderscore}{\kern0pt}ren}\ {\isacharparenleft}{\kern0pt}\isaconst{sri{\isacharunderscore}{\kern0pt}tab{\isachardot}{\kern0pt}rku{\isacharunderscore}{\kern0pt}i}\ \isavar{E}\ \isavar{ar}\ \isavar{lv}\ \isavar{ante}{\isacharparenright}{\kern0pt}\ \isavar{c}{\isasymrbrakk}}%
}%
\SNIP{Hybrids-Paper-Statements:thm:rku-sim-step+1-0}{%
\isakeywordONE{thm}\isamarkupfalse%
\ rku{\isacharunderscore}{\kern0pt}sim{\isacharunderscore}{\kern0pt}step%
\isanewline%
}%
\SNIP{Hybrids-Paper-Statements:thm:rku-sim-step+1-1}{%
\isa{{\isasymlbrakk}\isaconst{sri{\isacharunderscore}{\kern0pt}tab{\isacharunderscore}{\kern0pt}lv}\ \isavar{slt}\ \isavar{sR}\ \isavar{E}\ \isavar{ar}\ \isavar{lv}\ \isavar{ante}{\isacharsemicolon}{\kern0pt}\ \isaconst{sri{\isacharunderscore}{\kern0pt}host{\isachardot}{\kern0pt}sri{\isacharunderscore}{\kern0pt}derives}\ \isavar{E}\ \isavar{ar}\ \isavar{ante}\ \isaconst{sri{\isacharunderscore}{\kern0pt}noX}\ {\isacharparenleft}{\kern0pt}{\isasymlambda}{\isacharunderscore}{\kern0pt}\ {\isacharunderscore}{\kern0pt}{\isachardot}{\kern0pt}\ {\isacharbrackleft}{\kern0pt}{\isacharbrackright}{\kern0pt}{\isacharparenright}{\kern0pt}\ \isavar{P}\ \isavar{{\isasymGamma}}\ \isavar{c}{\isasymrbrakk}\ {\isasymLongrightarrow}\ \isaconst{sri{\isacharunderscore}{\kern0pt}host{\isachardot}{\kern0pt}sri{\isacharunderscore}{\kern0pt}derives}\ \isaconst{rku{\isacharunderscore}{\kern0pt}E}\ \isaconst{rku{\isacharunderscore}{\kern0pt}ar}\ \isaconst{rku{\isacharunderscore}{\kern0pt}ante}\ \isaconst{sri{\isacharunderscore}{\kern0pt}noX}\ {\isacharparenleft}{\kern0pt}{\isasymlambda}{\isacharunderscore}{\kern0pt}\ {\isacharunderscore}{\kern0pt}{\isachardot}{\kern0pt}\ {\isacharbrackleft}{\kern0pt}{\isacharbrackright}{\kern0pt}{\isacharparenright}{\kern0pt}\ {\isacharparenleft}{\kern0pt}\isaconst{sri{\isacharunderscore}{\kern0pt}tab{\isachardot}{\kern0pt}rku{\isacharunderscore}{\kern0pt}rnP}\ \isavar{E}\ \isavar{ar}\ \isavar{lv}\ \isavar{ante}\ \isavar{P}{\isacharparenright}{\kern0pt}\ {\isacharparenleft}{\kern0pt}\isaconst{rku{\isacharunderscore}{\kern0pt}ren}\ {\isacharparenleft}{\kern0pt}\isaconst{sri{\isacharunderscore}{\kern0pt}tab{\isachardot}{\kern0pt}rku{\isacharunderscore}{\kern0pt}i}\ \isavar{E}\ \isavar{ar}\ \isavar{lv}\ \isavar{ante}{\isacharparenright}{\kern0pt}\ {\isacharbar}{\kern0pt}{\isacharbackquote}{\kern0pt}{\isacharbar}{\kern0pt}\ \isavar{{\isasymGamma}}{\isacharparenright}{\kern0pt}\ {\isacharparenleft}{\kern0pt}\isaconst{rku{\isacharunderscore}{\kern0pt}ren}\ {\isacharparenleft}{\kern0pt}\isaconst{sri{\isacharunderscore}{\kern0pt}tab{\isachardot}{\kern0pt}rku{\isacharunderscore}{\kern0pt}i}\ \isavar{E}\ \isavar{ar}\ \isavar{lv}\ \isavar{ante}{\isacharparenright}{\kern0pt}\ \isavar{c}{\isacharparenright}{\kern0pt}}%
}%
\SNIP{Hybrids-Paper-Statements:thm:rku-sim-valid+1-0}{%
\isakeywordONE{thm}\isamarkupfalse%
\ rku{\isacharunderscore}{\kern0pt}sim{\isacharunderscore}{\kern0pt}valid%
\isanewline%
}%
\SNIP{Hybrids-Paper-Statements:thm:rku-sim-valid+1-1}{%
\isa{{\isasymlbrakk}\isaconst{sri{\isacharunderscore}{\kern0pt}tab{\isacharunderscore}{\kern0pt}lv}\ \isavar{slt}\ \isavar{sR}\ \isavar{E}\ \isavar{ar}\ \isavar{lv}\ \isavar{ante}{\isacharsemicolon}{\kern0pt}\ \isaconst{prf{\isacharunderscore}{\kern0pt}derives{\isachardot}{\kern0pt}valid}\ {\isacharparenleft}{\kern0pt}\isaconst{sri{\isacharunderscore}{\kern0pt}host{\isachardot}{\kern0pt}sri{\isacharunderscore}{\kern0pt}derives}\ \isavar{E}\ \isavar{ar}\ \isavar{ante}\ \isaconst{sri{\isacharunderscore}{\kern0pt}noX}\ {\isacharparenleft}{\kern0pt}{\isasymlambda}{\isacharunderscore}{\kern0pt}\ {\isacharunderscore}{\kern0pt}{\isachardot}{\kern0pt}\ {\isacharbrackleft}{\kern0pt}{\isacharbrackright}{\kern0pt}{\isacharparenright}{\kern0pt}{\isacharparenright}{\kern0pt}\ \isavar{P}{\isasymrbrakk}\ {\isasymLongrightarrow}\ \isaconst{prf{\isacharunderscore}{\kern0pt}derives{\isachardot}{\kern0pt}valid}\ {\isacharparenleft}{\kern0pt}\isaconst{sri{\isacharunderscore}{\kern0pt}host{\isachardot}{\kern0pt}sri{\isacharunderscore}{\kern0pt}derives}\ \isaconst{rku{\isacharunderscore}{\kern0pt}E}\ \isaconst{rku{\isacharunderscore}{\kern0pt}ar}\ \isaconst{rku{\isacharunderscore}{\kern0pt}ante}\ \isaconst{sri{\isacharunderscore}{\kern0pt}noX}\ {\isacharparenleft}{\kern0pt}{\isasymlambda}{\isacharunderscore}{\kern0pt}\ {\isacharunderscore}{\kern0pt}{\isachardot}{\kern0pt}\ {\isacharbrackleft}{\kern0pt}{\isacharbrackright}{\kern0pt}{\isacharparenright}{\kern0pt}{\isacharparenright}{\kern0pt}\ {\isacharparenleft}{\kern0pt}\isaconst{sri{\isacharunderscore}{\kern0pt}tab{\isachardot}{\kern0pt}rku{\isacharunderscore}{\kern0pt}rnP}\ \isavar{E}\ \isavar{ar}\ \isavar{lv}\ \isavar{ante}\ \isavar{P}{\isacharparenright}{\kern0pt}}%
}%
\SNIP{Hybrids-Paper-Statements:thm:rku-sim-wft+1-0}{%
\isakeywordONE{thm}\isamarkupfalse%
\ rku{\isacharunderscore}{\kern0pt}sim{\isacharunderscore}{\kern0pt}wft%
\isanewline%
}%
\SNIP{Hybrids-Paper-Statements:thm:rku-sim-wft+1-1}{%
\isa{{\isasymlbrakk}\isaconst{sri{\isacharunderscore}{\kern0pt}tab{\isacharunderscore}{\kern0pt}lv}\ \isavar{slt}\ \isavar{sR}\ \isavar{E}\ \isavar{ar}\ \isavar{lv}\ \isavar{ante}{\isacharsemicolon}{\kern0pt}\ \isaconst{prf{\isacharunderscore}{\kern0pt}derives{\isachardot}{\kern0pt}entails}\ {\isacharparenleft}{\kern0pt}\isaconst{sri{\isacharunderscore}{\kern0pt}host{\isachardot}{\kern0pt}sri{\isacharunderscore}{\kern0pt}derives}\ \isavar{E}\ \isavar{ar}\ \isavar{ante}\ \isaconst{sri{\isacharunderscore}{\kern0pt}noX}\ {\isacharparenleft}{\kern0pt}{\isasymlambda}{\isacharunderscore}{\kern0pt}\ {\isacharunderscore}{\kern0pt}{\isachardot}{\kern0pt}\ {\isacharbrackleft}{\kern0pt}{\isacharbrackright}{\kern0pt}{\isacharparenright}{\kern0pt}{\isacharparenright}{\kern0pt}\ {\isasymemptyset}\ \isavar{c}{\isacharsemicolon}{\kern0pt}\ \isaconst{wft}\ \isavar{c}{\isasymrbrakk}\ {\isasymLongrightarrow}\ \isaconst{prf{\isacharunderscore}{\kern0pt}derives{\isachardot}{\kern0pt}entails}\ {\isacharparenleft}{\kern0pt}\isaconst{sri{\isacharunderscore}{\kern0pt}host{\isachardot}{\kern0pt}sri{\isacharunderscore}{\kern0pt}derives}\ \isaconst{rku{\isacharunderscore}{\kern0pt}E}\ \isaconst{rku{\isacharunderscore}{\kern0pt}ar}\ \isaconst{rku{\isacharunderscore}{\kern0pt}ante}\ \isaconst{sri{\isacharunderscore}{\kern0pt}noX}\ {\isacharparenleft}{\kern0pt}{\isasymlambda}{\isacharunderscore}{\kern0pt}\ {\isacharunderscore}{\kern0pt}{\isachardot}{\kern0pt}\ {\isacharbrackleft}{\kern0pt}{\isacharbrackright}{\kern0pt}{\isacharparenright}{\kern0pt}{\isacharparenright}{\kern0pt}\ {\isasymemptyset}\ \isavar{c}}%
}%
\SNIP{Hybrids-Paper-Statements:thm:rku-sim-wrows+1-0}{%
\isakeywordONE{thm}\isamarkupfalse%
\ rku{\isacharunderscore}{\kern0pt}sim{\isacharunderscore}{\kern0pt}wrows%
\isanewline%
}%
\SNIP{Hybrids-Paper-Statements:thm:rku-sim-wrows+1-1}{%
\isa{{\isasymlbrakk}\isaconst{sri{\isacharunderscore}{\kern0pt}tab{\isacharunderscore}{\kern0pt}lv}\ \isavar{slt}\ \isavar{sR}\ \isavar{E}\ \isavar{ar}\ \isavar{lv}\ \isavar{ante}{\isacharsemicolon}{\kern0pt}\ \isaconst{sri{\isacharunderscore}{\kern0pt}tab{\isachardot}{\kern0pt}sri{\isacharunderscore}{\kern0pt}wrows}\ \isavar{E}\ \isavar{P}\ \isavar{{\isasymGamma}}\ \isavar{c}{\isasymrbrakk}\ {\isasymLongrightarrow}\ \isaconst{sri{\isacharunderscore}{\kern0pt}tab{\isachardot}{\kern0pt}sri{\isacharunderscore}{\kern0pt}wrows}\ \isaconst{rku{\isacharunderscore}{\kern0pt}E}\ {\isacharparenleft}{\kern0pt}\isaconst{sri{\isacharunderscore}{\kern0pt}tab{\isachardot}{\kern0pt}rku{\isacharunderscore}{\kern0pt}rnP}\ \isavar{E}\ \isavar{ar}\ \isavar{lv}\ \isavar{ante}\ \isavar{P}{\isacharparenright}{\kern0pt}\ {\isacharparenleft}{\kern0pt}\isaconst{rku{\isacharunderscore}{\kern0pt}ren}\ {\isacharparenleft}{\kern0pt}\isaconst{sri{\isacharunderscore}{\kern0pt}tab{\isachardot}{\kern0pt}rku{\isacharunderscore}{\kern0pt}i}\ \isavar{E}\ \isavar{ar}\ \isavar{lv}\ \isavar{ante}{\isacharparenright}{\kern0pt}\ {\isacharbar}{\kern0pt}{\isacharbackquote}{\kern0pt}{\isacharbar}{\kern0pt}\ \isavar{{\isasymGamma}}{\isacharparenright}{\kern0pt}\ {\isacharparenleft}{\kern0pt}\isaconst{rku{\isacharunderscore}{\kern0pt}ren}\ {\isacharparenleft}{\kern0pt}\isaconst{sri{\isacharunderscore}{\kern0pt}tab{\isachardot}{\kern0pt}rku{\isacharunderscore}{\kern0pt}i}\ \isavar{E}\ \isavar{ar}\ \isavar{lv}\ \isavar{ante}{\isacharparenright}{\kern0pt}\ \isavar{c}{\isacharparenright}{\kern0pt}}%
}%
\SNIP{Hybrids-Paper-Statements:thm:rku-xfer-I+1-0}{%
\isakeywordONE{thm}\isamarkupfalse%
\ rku{\isacharunderscore}{\kern0pt}xfer{\isacharunderscore}{\kern0pt}I%
\isanewline%
}%
\SNIP{Hybrids-Paper-Statements:thm:rku-xfer-I+1-1}{%
\isa{{\isasymlbrakk}\isaconst{sri{\isacharunderscore}{\kern0pt}tab{\isacharunderscore}{\kern0pt}lv}\ \isavar{slt}\ \isavar{sR}\ \isavar{E}\ \isavar{ar}\ \isavar{lv}\ \isavar{ante}{\isacharsemicolon}{\kern0pt}\ \isaconst{sri{\isacharunderscore}{\kern0pt}tab{\isachardot}{\kern0pt}sri{\isacharunderscore}{\kern0pt}I}\ \isavar{E}\ \isavar{ar}\ \isavar{ante}\ \isavar{P}\ \isavar{{\isasymGamma}}\ \isavar{c}{\isasymrbrakk}\ {\isasymLongrightarrow}\ \isaconst{sri{\isacharunderscore}{\kern0pt}tab{\isachardot}{\kern0pt}sri{\isacharunderscore}{\kern0pt}I}\ \isaconst{rku{\isacharunderscore}{\kern0pt}E}\ \isaconst{rku{\isacharunderscore}{\kern0pt}ar}\ \isaconst{rku{\isacharunderscore}{\kern0pt}ante}\ {\isacharparenleft}{\kern0pt}\isaconst{sri{\isacharunderscore}{\kern0pt}tab{\isachardot}{\kern0pt}rku{\isacharunderscore}{\kern0pt}rnP}\ \isavar{E}\ \isavar{ar}\ \isavar{lv}\ \isavar{ante}\ \isavar{P}{\isacharparenright}{\kern0pt}\ {\isacharparenleft}{\kern0pt}\isaconst{rku{\isacharunderscore}{\kern0pt}ren}\ {\isacharparenleft}{\kern0pt}\isaconst{sri{\isacharunderscore}{\kern0pt}tab{\isachardot}{\kern0pt}rku{\isacharunderscore}{\kern0pt}i}\ \isavar{E}\ \isavar{ar}\ \isavar{lv}\ \isavar{ante}{\isacharparenright}{\kern0pt}\ {\isacharbar}{\kern0pt}{\isacharbackquote}{\kern0pt}{\isacharbar}{\kern0pt}\ \isavar{{\isasymGamma}}{\isacharparenright}{\kern0pt}\ {\isacharparenleft}{\kern0pt}\isaconst{rku{\isacharunderscore}{\kern0pt}ren}\ {\isacharparenleft}{\kern0pt}\isaconst{sri{\isacharunderscore}{\kern0pt}tab{\isachardot}{\kern0pt}rku{\isacharunderscore}{\kern0pt}i}\ \isavar{E}\ \isavar{ar}\ \isavar{lv}\ \isavar{ante}{\isacharparenright}{\kern0pt}\ \isavar{c}{\isacharparenright}{\kern0pt}}%
}%
\SNIP{Hybrids-Paper-Statements:thm:sri-ante-lv-num+1-0}{%
\isakeywordONE{thm}\isamarkupfalse%
\ sri{\isacharunderscore}{\kern0pt}ante{\isacharunderscore}{\kern0pt}lv{\isacharunderscore}{\kern0pt}num%
\isanewline%
}%
\SNIP{Hybrids-Paper-Statements:thm:sri-ante-lv-num+1-1}{%
\isa{{\isasymlbrakk}\isaconst{sri{\isacharunderscore}{\kern0pt}tab{\isacharunderscore}{\kern0pt}lv}\ \isavar{slt}\ \isavar{sR}\ \isavar{E}\ \isavar{ar}\ \isavar{lv}\ \isavar{ante}{\isacharsemicolon}{\kern0pt}\ \isavar{k}\ {\isasymin}\ \isavar{E}{\isacharsemicolon}{\kern0pt}\ \isaconst{length}\ \isavar{ns}\ {\isacharequal}{\kern0pt}\ \isavar{ar}\ \isavar{k}{\isasymrbrakk}\ {\isasymLongrightarrow}\ \isaconst{sri{\isacharunderscore}{\kern0pt}ok}\ \isavar{E}\ {\isacharparenleft}{\kern0pt}{\isasymlambda}\isabound{j}{\isachardot}{\kern0pt}\ \isavar{lv}\ \isabound{j}\ {\isacharless}{\kern0pt}\ \isavar{lv}\ \isavar{k}{\isacharparenright}{\kern0pt}\ {\isacharparenleft}{\kern0pt}\isavar{ante}\ \isavar{k}\ {\isacharparenleft}{\kern0pt}\isaconst{map}\ \isaconst{trm{\isacharunderscore}{\kern0pt}num}\ \isavar{ns}{\isacharparenright}{\kern0pt}{\isacharparenright}{\kern0pt}}%
}%
\SNIP{Hybrids-Paper-Statements:context:rga+18-0}{%
\isakeywordONE{context}\isamarkupfalse%
\ rga%
}%
\SNIP{Hybrids-Paper-Statements:thm:cmp-correct-num+1-0}{%
\isakeywordONE{thm}\isamarkupfalse%
\ cmp{\isacharunderscore}{\kern0pt}correct{\isacharunderscore}{\kern0pt}num%
\isanewline%
}%
\SNIP{Hybrids-Paper-Statements:thm:cmp-correct-num+1-1}{%
\isa{{\isasymexists}\isabound{s}{\isachardot}{\kern0pt}\ \isaconst{osr}\ \isabound{s}\ {\isacharparenleft}{\kern0pt}\isaconst{cmp}\ \isavar{f}\ \isactrlbold {\isasymcdot}\ {\isacharparenleft}{\kern0pt}\isactrlbold n\isavar{x}{\isacharparenright}{\kern0pt}\ \isactrlbold {\isasymcdot}\ {\isacharparenleft}{\kern0pt}\isactrlbold n\isavar{y}{\isacharparenright}{\kern0pt}{\isacharparenright}{\kern0pt}\ {\isacharparenleft}{\kern0pt}\isaconst{pr{\isadigit{2}}fi}\ \isavar{f}\ \isavar{x}\ \isavar{y}{\isacharparenright}{\kern0pt}}%
}%
\SNIP{Hybrids-Paper-Statements:thm:compl-diagK-iff+1-0}{%
\isakeywordONE{thm}\isamarkupfalse%
\ compl{\isacharunderscore}{\kern0pt}diagK{\isacharunderscore}{\kern0pt}iff%
\isanewline%
}%
\SNIP{Hybrids-Paper-Statements:thm:compl-diagK-iff+1-1}{%
\isa{{\isacharparenleft}{\kern0pt}\isavar{x}\ {\isasymin}\ {\isacharminus}{\kern0pt}\ \isaconst{diagK}{\isacharparenright}{\kern0pt}\ {\isacharequal}{\kern0pt}\ {\isacharparenleft}{\kern0pt}{\isasymforall}\isabound{n}{\isachardot}{\kern0pt}\ \isaconst{sfApp}\ {\isasymlangle}\isavar{x}{\isacharcomma}{\kern0pt}\isavar{x}{\isasymrangle}\ \isabound{n}\ {\isacharequal}{\kern0pt}\ {\isadigit{0}}{\isacharparenright}{\kern0pt}}%
}%
\SNIP{Hybrids-Paper-Statements:thm:gd-all+1-0}{%
\isakeywordONE{thm}\isamarkupfalse%
\ gd{\isacharunderscore}{\kern0pt}all%
\isanewline%
}%
\SNIP{Hybrids-Paper-Statements:thm:gd-all+1-1}{%
\isa{\isaconst{sri{\isacharunderscore}{\kern0pt}gd}\ \isavar{slt}\ \isavar{sR}\ \isavar{E}\ \isavar{rk}\ \isavar{ar}\ \isavar{r{\isadigit{0}}{\isachardot}{\kern0pt}{\isadigit{0}}}\ \isavar{{\isasymbeta}}\ {\isacharparenleft}{\kern0pt}\isaconst{insert}\ {\isadigit{0}}\ {\isacharparenleft}{\kern0pt}\isaconst{Suc}\ {\isacharbackquote}{\kern0pt}\ \isavar{N}{\isacharparenright}{\kern0pt}{\isacharparenright}{\kern0pt}\ {\isacharparenleft}{\kern0pt}\isaconst{Suc}\ {\isacharbackquote}{\kern0pt}\ \isavar{M}{\isacharparenright}{\kern0pt}\ \isavar{b}\ {\isasymLongrightarrow}\ \isaconst{sri{\isacharunderscore}{\kern0pt}gd}\ \isavar{slt}\ \isavar{sR}\ \isavar{E}\ \isavar{rk}\ \isavar{ar}\ \isavar{r{\isadigit{0}}{\isachardot}{\kern0pt}{\isadigit{0}}}\ \isavar{{\isasymbeta}}\ \isavar{N}\ \isavar{M}\ {\isacharparenleft}{\kern0pt}\isactrlbold A\ \isactrlbold {\isasymcdot}\ {\isacharparenleft}{\kern0pt}\isactrlbold {\isasymlambda}\isavar{b}{\isacharparenright}{\kern0pt}{\isacharparenright}{\kern0pt}}%
}%
\SNIP{Hybrids-Paper-Statements:thm:gd-eq+1-0}{%
\isakeywordONE{thm}\isamarkupfalse%
\ gd{\isacharunderscore}{\kern0pt}eq%
\isanewline%
}%
\SNIP{Hybrids-Paper-Statements:thm:gd-eq+1-1}{%
\isa{{\isasymlbrakk}\isavar{x}\ {\isasymin}\ \isavar{N}{\isacharsemicolon}{\kern0pt}\ \isaconst{sri{\isacharunderscore}{\kern0pt}low}\ {\isacharparenleft}{\kern0pt}\isavar{slt}\ \isavar{r{\isadigit{0}}{\isachardot}{\kern0pt}{\isadigit{0}}}{\isacharparenright}{\kern0pt}\ \isavar{{\isasymbeta}}\ \isavar{M}\ \isavar{a}{\isacharsemicolon}{\kern0pt}\ \isaconst{sri{\isacharunderscore}{\kern0pt}gd}\ \isavar{slt}\ \isavar{sR}\ \isavar{E}\ \isavar{rk}\ \isavar{ar}\ \isavar{r{\isadigit{0}}{\isachardot}{\kern0pt}{\isadigit{0}}}\ \isavar{{\isasymbeta}}\ \isavar{N}\ {\isacharparenleft}{\kern0pt}\isaconst{insert}\ \isavar{x}\ \isavar{M}{\isacharparenright}{\kern0pt}\ \isavar{t}{\isasymrbrakk}\ {\isasymLongrightarrow}\ \isaconst{sri{\isacharunderscore}{\kern0pt}gd}\ \isavar{slt}\ \isavar{sR}\ \isavar{E}\ \isavar{rk}\ \isavar{ar}\ \isavar{r{\isadigit{0}}{\isachardot}{\kern0pt}{\isadigit{0}}}\ \isavar{{\isasymbeta}}\ \isavar{N}\ \isavar{M}\ {\isacharparenleft}{\kern0pt}\isactrlbold {\isasymnot}\isaconst{trmVar}\ \isavar{x}\ \isactrlbold {\isacharequal}{\kern0pt}\ \isavar{a}\ \isactrlbold {\isasymor}\ \isavar{t}{\isacharparenright}{\kern0pt}}%
}%
\SNIP{Hybrids-Paper-Statements:thm:gd-eqn+1-0}{%
\isakeywordONE{thm}\isamarkupfalse%
\ gd{\isacharunderscore}{\kern0pt}eqn%
\isanewline%
}%
\SNIP{Hybrids-Paper-Statements:thm:gd-eqn+1-1}{%
\isa{\isavar{m}\ {\isasymnoteq}\ \isavar{n}\ {\isasymor}\ \isaconst{sri{\isacharunderscore}{\kern0pt}gd}\ \isavar{slt}\ \isavar{sR}\ \isavar{E}\ \isavar{rk}\ \isavar{ar}\ \isavar{r{\isadigit{0}}{\isachardot}{\kern0pt}{\isadigit{0}}}\ \isavar{{\isasymbeta}}\ \isavar{N}\ \isavar{M}\ \isavar{t}\ {\isasymLongrightarrow}\ \isaconst{sri{\isacharunderscore}{\kern0pt}gd}\ \isavar{slt}\ \isavar{sR}\ \isavar{E}\ \isavar{rk}\ \isavar{ar}\ \isavar{r{\isadigit{0}}{\isachardot}{\kern0pt}{\isadigit{0}}}\ \isavar{{\isasymbeta}}\ \isavar{N}\ \isavar{M}\ {\isacharparenleft}{\kern0pt}\isactrlbold {\isasymnot}\isactrlbold n\isavar{m}\ \isactrlbold {\isacharequal}{\kern0pt}\ \isactrlbold n\isavar{n}\ \isactrlbold {\isasymor}\ \isavar{t}{\isacharparenright}{\kern0pt}}%
}%
\SNIP{Hybrids-Paper-Statements:thm:gd-eqs+1-0}{%
\isakeywordONE{thm}\isamarkupfalse%
\ gd{\isacharunderscore}{\kern0pt}eqs%
\isanewline%
}%
\SNIP{Hybrids-Paper-Statements:thm:gd-eqs+1-1}{%
\isa{{\isasymlbrakk}\isavar{y}\ {\isasymin}\ \isavar{M}{\isacharsemicolon}{\kern0pt}\ {\isasymnot}\ \isavar{slt}\ \isavar{r{\isadigit{0}}{\isachardot}{\kern0pt}{\isadigit{0}}}\ \isavar{m}\ \isavar{{\isasymbeta}}\ {\isasymor}\ \isaconst{sri{\isacharunderscore}{\kern0pt}gd}\ \isavar{slt}\ \isavar{sR}\ \isavar{E}\ \isavar{rk}\ \isavar{ar}\ \isavar{r{\isadigit{0}}{\isachardot}{\kern0pt}{\isadigit{0}}}\ \isavar{{\isasymbeta}}\ \isavar{N}\ \isavar{M}\ \isavar{t}{\isasymrbrakk}\ {\isasymLongrightarrow}\ \isaconst{sri{\isacharunderscore}{\kern0pt}gd}\ \isavar{slt}\ \isavar{sR}\ \isavar{E}\ \isavar{rk}\ \isavar{ar}\ \isavar{r{\isadigit{0}}{\isachardot}{\kern0pt}{\isadigit{0}}}\ \isavar{{\isasymbeta}}\ \isavar{N}\ \isavar{M}\ {\isacharparenleft}{\kern0pt}\isactrlbold {\isasymnot}\isactrlbold n\isavar{m}\ \isactrlbold {\isacharequal}{\kern0pt}\ \isaconst{trmVar}\ \isavar{y}\ \isactrlbold {\isasymor}\ \isavar{t}{\isacharparenright}{\kern0pt}}%
}%
\SNIP{Hybrids-Paper-Statements:thm:gd-inst+1-0}{%
\isakeywordONE{thm}\isamarkupfalse%
\ gd{\isacharunderscore}{\kern0pt}inst%
\isanewline%
}%
\SNIP{Hybrids-Paper-Statements:thm:gd-inst+1-1}{%
\isa{\isaconst{sri{\isacharunderscore}{\kern0pt}gd}\ \isavar{slt}\ \isavar{sR}\ \isavar{E}\ \isavar{rk}\ \isavar{ar}\ \isavar{r{\isadigit{0}}{\isachardot}{\kern0pt}{\isadigit{0}}}\ \isavar{{\isasymbeta}}\ {\isacharparenleft}{\kern0pt}\isaconst{insert}\ {\isadigit{0}}\ {\isacharparenleft}{\kern0pt}\isaconst{Suc}\ {\isacharbackquote}{\kern0pt}\ \isavar{N}{\isacharparenright}{\kern0pt}{\isacharparenright}{\kern0pt}\ {\isacharparenleft}{\kern0pt}\isaconst{Suc}\ {\isacharbackquote}{\kern0pt}\ \isavar{M}{\isacharparenright}{\kern0pt}\ \isavar{b}\ {\isasymLongrightarrow}\ \isaconst{sri{\isacharunderscore}{\kern0pt}gd}\ \isavar{slt}\ \isavar{sR}\ \isavar{E}\ \isavar{rk}\ \isavar{ar}\ \isavar{r{\isadigit{0}}{\isachardot}{\kern0pt}{\isadigit{0}}}\ \isavar{{\isasymbeta}}\ \isavar{N}\ \isavar{M}\ {\isacharparenleft}{\kern0pt}{\isacharparenleft}{\kern0pt}\isactrlbold {\isasymlambda}\isavar{b}{\isacharparenright}{\kern0pt}\ \isactrlbold {\isasymcdot}\ {\isacharparenleft}{\kern0pt}\isactrlbold n\isavar{n}{\isacharparenright}{\kern0pt}{\isacharparenright}{\kern0pt}}%
}%
\SNIP{Hybrids-Paper-Statements:thm:gd-lt+1-0}{%
\isakeywordONE{thm}\isamarkupfalse%
\ gd{\isacharunderscore}{\kern0pt}lt%
\isanewline%
}%
\SNIP{Hybrids-Paper-Statements:thm:gd-lt+1-1}{%
\isa{{\isasymlbrakk}\isavar{x}\ {\isasymin}\ \isavar{N}{\isacharsemicolon}{\kern0pt}\ \isaconst{sri{\isacharunderscore}{\kern0pt}gd}\ \isavar{slt}\ \isavar{sR}\ \isavar{E}\ \isavar{rk}\ \isavar{ar}\ \isavar{r{\isadigit{0}}{\isachardot}{\kern0pt}{\isadigit{0}}}\ \isavar{{\isasymbeta}}\ \isavar{N}\ {\isacharparenleft}{\kern0pt}\isaconst{insert}\ \isavar{x}\ \isavar{M}{\isacharparenright}{\kern0pt}\ \isavar{t}{\isasymrbrakk}\ {\isasymLongrightarrow}\ \isaconst{sri{\isacharunderscore}{\kern0pt}gd}\ \isavar{slt}\ \isavar{sR}\ \isavar{E}\ \isavar{rk}\ \isavar{ar}\ \isavar{r{\isadigit{0}}{\isachardot}{\kern0pt}{\isadigit{0}}}\ \isavar{{\isasymbeta}}\ \isavar{N}\ \isavar{M}\ {\isacharparenleft}{\kern0pt}\isactrlbold {\isasymnot}\isavar{sR}\ \isavar{r{\isadigit{0}}{\isachardot}{\kern0pt}{\isadigit{0}}}\ \isactrlbold {\isasymcdot}\ \isaconst{trmVar}\ \isavar{x}\ \isactrlbold {\isasymcdot}\ {\isacharparenleft}{\kern0pt}\isactrlbold n\isavar{{\isasymbeta}}{\isacharparenright}{\kern0pt}\ \isactrlbold {\isasymor}\ \isavar{t}{\isacharparenright}{\kern0pt}}%
}%
\SNIP{Hybrids-Paper-Statements:thm:gd-ltn+1-0}{%
\isakeywordONE{thm}\isamarkupfalse%
\ gd{\isacharunderscore}{\kern0pt}ltn%
\isanewline%
}%
\SNIP{Hybrids-Paper-Statements:thm:gd-ltn+1-1}{%
\isa{{\isasymnot}\ \isavar{slt}\ \isavar{r{\isadigit{0}}{\isachardot}{\kern0pt}{\isadigit{0}}}\ \isavar{n}\ \isavar{{\isasymbeta}}\ {\isasymor}\ \isaconst{sri{\isacharunderscore}{\kern0pt}gd}\ \isavar{slt}\ \isavar{sR}\ \isavar{E}\ \isavar{rk}\ \isavar{ar}\ \isavar{r{\isadigit{0}}{\isachardot}{\kern0pt}{\isadigit{0}}}\ \isavar{{\isasymbeta}}\ \isavar{N}\ \isavar{M}\ \isavar{t}\ {\isasymLongrightarrow}\ \isaconst{sri{\isacharunderscore}{\kern0pt}gd}\ \isavar{slt}\ \isavar{sR}\ \isavar{E}\ \isavar{rk}\ \isavar{ar}\ \isavar{r{\isadigit{0}}{\isachardot}{\kern0pt}{\isadigit{0}}}\ \isavar{{\isasymbeta}}\ \isavar{N}\ \isavar{M}\ {\isacharparenleft}{\kern0pt}\isactrlbold {\isasymnot}\isavar{sR}\ \isavar{r{\isadigit{0}}{\isachardot}{\kern0pt}{\isadigit{0}}}\ \isactrlbold {\isasymcdot}\ {\isacharparenleft}{\kern0pt}\isactrlbold n\isavar{n}{\isacharparenright}{\kern0pt}\ \isactrlbold {\isasymcdot}\ {\isacharparenleft}{\kern0pt}\isactrlbold n\isavar{{\isasymbeta}}{\isacharparenright}{\kern0pt}\ \isactrlbold {\isasymor}\ \isavar{t}{\isacharparenright}{\kern0pt}}%
}%
\SNIP{Hybrids-Paper-Statements:thm:gd-opr+1-0}{%
\isakeywordONE{thm}\isamarkupfalse%
\ gd{\isacharunderscore}{\kern0pt}opr%
\isanewline%
}%
\SNIP{Hybrids-Paper-Statements:thm:gd-opr+1-1}{%
\isa{{\isasymlbrakk}\isavar{op}\ {\isasymin}\ \isavar{E}\ {\isasymlongrightarrow}\ \isavar{rk}\ \isavar{op}\ {\isacharless}{\kern0pt}\ \isavar{r{\isadigit{0}}{\isachardot}{\kern0pt}{\isadigit{0}}}{\isacharsemicolon}{\kern0pt}\ {\isasymforall}\isabound{t}{\isasymin}\isaconst{set}\ \isavar{ts}{\isachardot}{\kern0pt}\ \isaconst{sri{\isacharunderscore}{\kern0pt}gd}\ \isavar{slt}\ \isavar{sR}\ \isavar{E}\ \isavar{rk}\ \isavar{ar}\ \isavar{r{\isadigit{0}}{\isachardot}{\kern0pt}{\isadigit{0}}}\ \isavar{{\isasymbeta}}\ {\isacharparenleft}{\kern0pt}\isaconst{sri{\isacharunderscore}{\kern0pt}shs}\ \isavar{nb}\ \isavar{N}{\isacharparenright}{\kern0pt}\ {\isacharparenleft}{\kern0pt}\isaconst{sri{\isacharunderscore}{\kern0pt}shs}\ \isavar{nb}\ \isavar{M}{\isacharparenright}{\kern0pt}\ \isabound{t}{\isasymrbrakk}\ {\isasymLongrightarrow}\ \isaconst{sri{\isacharunderscore}{\kern0pt}gd}\ \isavar{slt}\ \isavar{sR}\ \isavar{E}\ \isavar{rk}\ \isavar{ar}\ \isavar{r{\isadigit{0}}{\isachardot}{\kern0pt}{\isadigit{0}}}\ \isavar{{\isasymbeta}}\ \isavar{N}\ \isavar{M}\ {\isacharparenleft}{\kern0pt}\isaconst{trmOpr}\ \isavar{op}\ \isavar{nb}\ \isavar{ts}{\isacharparenright}{\kern0pt}}%
}%
\SNIP{Hybrids-Paper-Statements:thm:gd-sp+1-0}{%
\isakeywordONE{thm}\isamarkupfalse%
\ gd{\isacharunderscore}{\kern0pt}sp%
\isanewline%
}%
\SNIP{Hybrids-Paper-Statements:thm:gd-sp+1-1}{%
\isa{{\isasymlbrakk}\isavar{j}\ {\isasymin}\ \isavar{E}{\isacharsemicolon}{\kern0pt}\ \isavar{rk}\ \isavar{j}\ {\isacharequal}{\kern0pt}\ \isavar{r{\isadigit{0}}{\isachardot}{\kern0pt}{\isadigit{0}}}{\isacharsemicolon}{\kern0pt}\ {\isadigit{0}}\ {\isacharless}{\kern0pt}\ \isavar{ar}\ \isavar{j}{\isacharsemicolon}{\kern0pt}\ \isaconst{sri{\isacharunderscore}{\kern0pt}low}\ {\isacharparenleft}{\kern0pt}\isavar{slt}\ \isavar{r{\isadigit{0}}{\isachardot}{\kern0pt}{\isadigit{0}}}{\isacharparenright}{\kern0pt}\ \isavar{{\isasymbeta}}\ \isavar{M}\ \isavar{a}{\isasymrbrakk}\ {\isasymLongrightarrow}\ \isaconst{sri{\isacharunderscore}{\kern0pt}gd}\ \isavar{slt}\ \isavar{sR}\ \isavar{E}\ \isavar{rk}\ \isavar{ar}\ \isavar{r{\isadigit{0}}{\isachardot}{\kern0pt}{\isadigit{0}}}\ \isavar{{\isasymbeta}}\ \isavar{N}\ \isavar{M}\ {\isacharparenleft}{\kern0pt}\isaconst{trmOpr}\ \isavar{j}\ {\isadigit{0}}\ {\isacharbrackleft}{\kern0pt}{\isacharbrackright}{\kern0pt}\ \isactrlbold {\isasymcdot}\ \isavar{a}{\isacharparenright}{\kern0pt}}%
}%
\SNIP{Hybrids-Paper-Statements:thm:gd-var+1-0}{%
\isakeywordONE{thm}\isamarkupfalse%
\ gd{\isacharunderscore}{\kern0pt}var%
\isanewline%
}%
\SNIP{Hybrids-Paper-Statements:thm:gd-var+1-1}{%
\isa{\isaconst{sri{\isacharunderscore}{\kern0pt}gd}\ \isavar{slt}\ \isavar{sR}\ \isavar{E}\ \isavar{rk}\ \isavar{ar}\ \isavar{r{\isadigit{0}}{\isachardot}{\kern0pt}{\isadigit{0}}}\ \isavar{{\isasymbeta}}\ \isavar{N}\ \isavar{M}\ {\isacharparenleft}{\kern0pt}\isaconst{trmVar}\ \isavar{x}{\isacharparenright}{\kern0pt}}%
}%
\SNIP{Hybrids-Paper-Statements:thm:gmkC-wft+1-0}{%
\isakeywordONE{thm}\isamarkupfalse%
\ gmkC{\isacharunderscore}{\kern0pt}wft%
\isanewline%
}%
\SNIP{Hybrids-Paper-Statements:thm:gmkC-wft+1-1}{%
\isa{{\isasymforall}\isabound{e}{\isasymin}\isaconst{set}\ \isavar{{\isasymrho}}{\isachardot}{\kern0pt}\ \isaconst{wft}\ \isabound{e}\ {\isasymLongrightarrow}\ \isaconst{wft}\ {\isacharparenleft}{\kern0pt}\isaconst{gmkC}\ \isavar{t}\ \isavar{{\isasymrho}}{\isacharparenright}{\kern0pt}}%
}%
\SNIP{Hybrids-Paper-Statements:thm:grk-C-N0+1-0}{%
\isakeywordONE{thm}\isamarkupfalse%
\ grk{\isacharunderscore}{\kern0pt}C{\isacharunderscore}{\kern0pt}N{\isadigit{0}}%
\isanewline%
}%
\SNIP{Hybrids-Paper-Statements:thm:grk-C-N0+1-1}{%
\isa{\isaconst{grk{\isacharunderscore}{\kern0pt}ent}\ \isavar{{\isasymTheta}}\ {\isacharparenleft}{\kern0pt}\isaconst{gmkC}\ \isavar{t}\ {\isacharbrackleft}{\kern0pt}{\isacharbrackright}{\kern0pt}\ \isactrlbold N{\isacharparenright}{\kern0pt}}%
}%
\SNIP{Hybrids-Paper-Statements:thm:grk-N01-E0+1-0}{%
\isakeywordONE{thm}\isamarkupfalse%
\ grk{\isacharunderscore}{\kern0pt}N{\isadigit{0}}{\isadigit{1}}{\isacharunderscore}{\kern0pt}E{\isadigit{0}}%
\isanewline%
}%
\SNIP{Hybrids-Paper-Statements:thm:grk-N01-E0+1-1}{%
\isa{{\isasymlbrakk}\isaconst{grk{\isacharunderscore}{\kern0pt}ent}\ \isavar{{\isasymTheta}}\ {\isacharparenleft}{\kern0pt}\isaconst{dper}\ \isaconst{DN}\ {\isacharparenleft}{\kern0pt}\isaconst{cmNum}\ \isactrlbold {\isadigit{0}}{\isacharparenright}{\kern0pt}\ {\isacharparenleft}{\kern0pt}\isaconst{cmApp}\ \isaconst{cmSuc}\ {\isacharparenleft}{\kern0pt}\isaconst{cmNum}\ \isactrlbold {\isadigit{0}}{\isacharparenright}{\kern0pt}{\isacharparenright}{\kern0pt}{\isacharparenright}{\kern0pt}{\isacharsemicolon}{\kern0pt}\ \isaconst{wftx}\ \isaconst{grk{\isacharunderscore}{\kern0pt}E}\ \isavar{c}{\isasymrbrakk}\ {\isasymLongrightarrow}\ \isaconst{grk{\isacharunderscore}{\kern0pt}ent}\ \isavar{{\isasymTheta}}\ \isavar{c}}%
}%
\SNIP{Hybrids-Paper-Statements:thm:grk-PiFin0-rel+1-0}{%
\isakeywordONE{thm}\isamarkupfalse%
\ grk{\isacharunderscore}{\kern0pt}PiFin{\isadigit{0}}{\isacharunderscore}{\kern0pt}rel%
\isanewline%
}%
\SNIP{Hybrids-Paper-Statements:thm:grk-PiFin0-rel+1-1}{%
\isa{{\isasymlbrakk}\isaconst{wftx}\ \isaconst{grk{\isacharunderscore}{\kern0pt}E}\ \isavar{z}{\isacharsemicolon}{\kern0pt}\ \isaconst{wftx}\ \isaconst{grk{\isacharunderscore}{\kern0pt}E}\ \isavar{z{\isacharprime}{\kern0pt}}{\isasymrbrakk}\ {\isasymLongrightarrow}\ \isaconst{grk{\isacharunderscore}{\kern0pt}ent}\ \isavar{{\isasymTheta}}\ {\isacharparenleft}{\kern0pt}\isaconst{rim{\isacharunderscore}{\kern0pt}per}\ \isaconst{grk{\isacharunderscore}{\kern0pt}imp}\ {\isacharparenleft}{\kern0pt}\isaconst{gmsPi}\ {\isacharparenleft}{\kern0pt}\isaconst{gmsFin}\ {\isadigit{0}}{\isacharparenright}{\kern0pt}\ {\isacharparenleft}{\kern0pt}\isaconst{gmsFin}\ {\isadigit{0}}{\isacharparenright}{\kern0pt}{\isacharparenright}{\kern0pt}\ \isaconst{gmsV}\ {\isacharbrackleft}{\kern0pt}{\isacharbrackright}{\kern0pt}\ \isavar{z}\ \isavar{z{\isacharprime}{\kern0pt}}{\isacharparenright}{\kern0pt}}%
}%
\SNIP{Hybrids-Paper-Statements:thm:grk-Rel-closed+1-0}{%
\isakeywordONE{thm}\isamarkupfalse%
\ grk{\isacharunderscore}{\kern0pt}Rel{\isacharunderscore}{\kern0pt}closed%
\isanewline%
}%
\SNIP{Hybrids-Paper-Statements:thm:grk-Rel-closed+1-1}{%
\isa{\isaconst{rim{\isacharunderscore}{\kern0pt}host{\isachardot}{\kern0pt}rim{\isacharunderscore}{\kern0pt}Rel}\ \isaconst{grk{\isacharunderscore}{\kern0pt}ent}\ \isaconst{grk{\isacharunderscore}{\kern0pt}imp}\ \isavar{{\isasymTheta}}\ {\isacharbrackleft}{\kern0pt}{\isacharbrackright}{\kern0pt}\ \isaconst{gmsV}\ {\isacharbrackleft}{\kern0pt}{\isacharbrackright}{\kern0pt}\ \isaconst{gmsV}\ {\isacharbrackleft}{\kern0pt}{\isacharbrackright}{\kern0pt}}%
}%
\SNIP{Hybrids-Paper-Statements:thm:grk-anteC-ante+1-0}{%
\isakeywordONE{thm}\isamarkupfalse%
\ grk{\isacharunderscore}{\kern0pt}anteC{\isacharunderscore}{\kern0pt}ante%
\isanewline%
}%
\SNIP{Hybrids-Paper-Statements:thm:grk-anteC-ante+1-1}{%
\isa{{\isasymlbrakk}\isavar{k}\ {\isasymin}\ \isaconst{grk{\isacharunderscore}{\kern0pt}E}{\isacharsemicolon}{\kern0pt}\ \isaconst{length}\ \isavar{ts}\ {\isacharequal}{\kern0pt}\ \isaconst{grk{\isacharunderscore}{\kern0pt}ar}\ \isavar{k}{\isasymrbrakk}\ {\isasymLongrightarrow}\ \isaconst{grk{\isacharunderscore}{\kern0pt}anteC}\ \isavar{k}\ {\isasymlbrace}\isavar{ts}{\isasymrbrace}\ {\isacharequal}{\kern0pt}\ {\isasymlbrace}\isaconst{grk{\isacharunderscore}{\kern0pt}ante}\ \isavar{k}\ \isavar{ts}{\isasymrbrace}}%
}%
\SNIP{Hybrids-Paper-Statements:thm:grk-ante-slots+1-0}{%
\isakeywordONE{thm}\isamarkupfalse%
\ grk{\isacharunderscore}{\kern0pt}ante{\isacharunderscore}{\kern0pt}slots%
\isanewline%
}%
\SNIP{Hybrids-Paper-Statements:thm:grk-ante-slots+1-1}{%
\isa{\isaconst{grk{\isacharunderscore}{\kern0pt}ante}\ {\isacharparenleft}{\kern0pt}\isaconst{grk{\isacharunderscore}{\kern0pt}enc}\ {\isacharparenleft}{\kern0pt}\isavar{D}{\isacharcomma}{\kern0pt}\ \isavar{n}{\isacharparenright}{\kern0pt}{\isacharparenright}{\kern0pt}\ {\isacharparenleft}{\kern0pt}\isavar{x}\ {\isacharhash}{\kern0pt}\ \isavar{x{\isacharprime}{\kern0pt}}\ {\isacharhash}{\kern0pt}\ \isavar{w}\ {\isacharhash}{\kern0pt}\ \isavar{es}{\isacharparenright}{\kern0pt}\ {\isacharequal}{\kern0pt}\ \isaconst{rim{\isacharunderscore}{\kern0pt}hyp}\ \isaconst{grk{\isacharunderscore}{\kern0pt}imp}\ \isavar{D}\ \isaconst{gmsV}\ \isavar{es}\ \isavar{x}\ \isavar{x{\isacharprime}{\kern0pt}}\ \isavar{w}}%
}%
\SNIP{Hybrids-Paper-Statements:thm:grk-arC-ar+1-0}{%
\isakeywordONE{thm}\isamarkupfalse%
\ grk{\isacharunderscore}{\kern0pt}arC{\isacharunderscore}{\kern0pt}ar%
\isanewline%
}%
\SNIP{Hybrids-Paper-Statements:thm:grk-arC-ar+1-1}{%
\isa{\isavar{k}\ {\isasymin}\ \isaconst{grk{\isacharunderscore}{\kern0pt}E}\ {\isasymLongrightarrow}\ \isaconst{grk{\isacharunderscore}{\kern0pt}arC}\ \isavar{k}\ \isavar{y}\ {\isacharequal}{\kern0pt}\ \isaconst{grk{\isacharunderscore}{\kern0pt}ar}\ \isavar{k}}%
}%
\SNIP{Hybrids-Paper-Statements:thm:grk-closed-El+1-0}{%
\isakeywordONE{thm}\isamarkupfalse%
\ grk{\isacharunderscore}{\kern0pt}closed{\isacharunderscore}{\kern0pt}El%
\isanewline%
}%
\SNIP{Hybrids-Paper-Statements:thm:grk-closed-El+1-1}{%
\isa{\isaconst{gml{\isacharunderscore}{\kern0pt}der}\ {\isacharparenleft}{\kern0pt}\isaconst{JEl}\ {\isacharbrackleft}{\kern0pt}{\isacharbrackright}{\kern0pt}\ \isavar{c}\ \isavar{A}{\isacharparenright}{\kern0pt}\ {\isasymLongrightarrow}\ \isaconst{grk{\isacharunderscore}{\kern0pt}ent}\ {\isasymemptyset}\ {\isacharparenleft}{\kern0pt}\isaconst{rim{\isacharunderscore}{\kern0pt}per}\ \isaconst{grk{\isacharunderscore}{\kern0pt}imp}\ {\isacharparenleft}{\kern0pt}\isaconst{gms{\isacharunderscore}{\kern0pt}erT}\ \isavar{A}{\isacharparenright}{\kern0pt}\ \isaconst{gmsV}\ {\isacharbrackleft}{\kern0pt}{\isacharbrackright}{\kern0pt}\ {\isacharparenleft}{\kern0pt}\isaconst{gmkC}\ {\isacharparenleft}{\kern0pt}\isaconst{gms{\isacharunderscore}{\kern0pt}erO}\ \isavar{c}{\isacharparenright}{\kern0pt}\ {\isacharbrackleft}{\kern0pt}{\isacharbrackright}{\kern0pt}{\isacharparenright}{\kern0pt}\ {\isacharparenleft}{\kern0pt}\isaconst{gmkC}\ {\isacharparenleft}{\kern0pt}\isaconst{gms{\isacharunderscore}{\kern0pt}erO}\ \isavar{c}{\isacharparenright}{\kern0pt}\ {\isacharbrackleft}{\kern0pt}{\isacharbrackright}{\kern0pt}{\isacharparenright}{\kern0pt}{\isacharparenright}{\kern0pt}}%
}%
\SNIP{Hybrids-Paper-Statements:thm:grk-closed-El0+1-0}{%
\isakeywordONE{thm}\isamarkupfalse%
\ grk{\isacharunderscore}{\kern0pt}closed{\isacharunderscore}{\kern0pt}El{\isadigit{0}}%
\isanewline%
}%
\SNIP{Hybrids-Paper-Statements:thm:grk-closed-El0+1-1}{%
\isa{\isaconst{gml{\isacharunderscore}{\kern0pt}der}\ {\isacharparenleft}{\kern0pt}\isaconst{JEl}\ {\isacharbrackleft}{\kern0pt}{\isacharbrackright}{\kern0pt}\ \isavar{c}\ \isavar{A}{\isacharparenright}{\kern0pt}\ {\isasymLongrightarrow}\ \isaconst{grk{\isacharunderscore}{\kern0pt}ent}\ \isavar{{\isasymTheta}}\ {\isacharparenleft}{\kern0pt}\isaconst{rim{\isacharunderscore}{\kern0pt}per}\ \isaconst{grk{\isacharunderscore}{\kern0pt}imp}\ {\isacharparenleft}{\kern0pt}\isaconst{gms{\isacharunderscore}{\kern0pt}erT}\ \isavar{A}{\isacharparenright}{\kern0pt}\ \isaconst{gmsV}\ {\isacharbrackleft}{\kern0pt}{\isacharbrackright}{\kern0pt}\ {\isacharparenleft}{\kern0pt}\isaconst{gmkC}\ {\isacharparenleft}{\kern0pt}\isaconst{gms{\isacharunderscore}{\kern0pt}erO}\ \isavar{c}{\isacharparenright}{\kern0pt}\ {\isacharbrackleft}{\kern0pt}{\isacharbrackright}{\kern0pt}{\isacharparenright}{\kern0pt}\ {\isacharparenleft}{\kern0pt}\isaconst{gmkC}\ {\isacharparenleft}{\kern0pt}\isaconst{gms{\isacharunderscore}{\kern0pt}erO}\ \isavar{c}{\isacharparenright}{\kern0pt}\ {\isacharbrackleft}{\kern0pt}{\isacharbrackright}{\kern0pt}{\isacharparenright}{\kern0pt}{\isacharparenright}{\kern0pt}}%
}%
\SNIP{Hybrids-Paper-Statements:thm:grk-cmVal-rga+1-0}{%
\isakeywordONE{thm}\isamarkupfalse%
\ grk{\isacharunderscore}{\kern0pt}cmVal{\isacharunderscore}{\kern0pt}rga%
\isanewline%
}%
\SNIP{Hybrids-Paper-Statements:thm:grk-cmVal-rga+1-1}{%
\isa{{\isasymlbrakk}{\isasymemptyset}\ {\isasymturnstile}\ \isavar{c}\ \isactrlbold N{\isacharsemicolon}{\kern0pt}\ \isaconst{grk{\isacharunderscore}{\kern0pt}ent}\ {\isasymemptyset}\ {\isacharparenleft}{\kern0pt}\isaconst{cmVal}\ \isavar{c}\ {\isacharparenleft}{\kern0pt}\isactrlbold n\isavar{n}{\isacharparenright}{\kern0pt}{\isacharparenright}{\kern0pt}{\isasymrbrakk}\ {\isasymLongrightarrow}\ {\isasymemptyset}\ {\isasymturnstile}\ \isaconst{cmVal}\ \isavar{c}\ {\isacharparenleft}{\kern0pt}\isactrlbold n\isavar{n}{\isacharparenright}{\kern0pt}}%
}%
\SNIP{Hybrids-Paper-Statements:thm:grk-cm-val-fun0+1-0}{%
\isakeywordONE{thm}\isamarkupfalse%
\ grk{\isacharunderscore}{\kern0pt}cm{\isacharunderscore}{\kern0pt}val{\isacharunderscore}{\kern0pt}fun{\isadigit{0}}%
\isanewline%
}%
\SNIP{Hybrids-Paper-Statements:thm:grk-cm-val-fun0+1-1}{%
\isa{{\isasymlbrakk}\isaconst{grk{\isacharunderscore}{\kern0pt}ent}\ \isavar{{\isasymTheta}}\ {\isacharparenleft}{\kern0pt}\isaconst{cmVal}\ \isavar{c}\ {\isacharparenleft}{\kern0pt}\isactrlbold n\isavar{a}{\isacharparenright}{\kern0pt}{\isacharparenright}{\kern0pt}{\isacharsemicolon}{\kern0pt}\ \isaconst{grk{\isacharunderscore}{\kern0pt}ent}\ \isavar{{\isasymTheta}}\ {\isacharparenleft}{\kern0pt}\isaconst{cmVal}\ \isavar{c}\ {\isacharparenleft}{\kern0pt}\isactrlbold n\isavar{b}{\isacharparenright}{\kern0pt}{\isacharparenright}{\kern0pt}{\isacharsemicolon}{\kern0pt}\ \isaconst{grk{\isacharunderscore}{\kern0pt}ent}\ \isavar{{\isasymTheta}}\ {\isacharparenleft}{\kern0pt}\isavar{c}\ \isactrlbold N{\isacharparenright}{\kern0pt}{\isasymrbrakk}\ {\isasymLongrightarrow}\ \isaconst{grk{\isacharunderscore}{\kern0pt}ent}\ \isavar{{\isasymTheta}}\ {\isacharparenleft}{\kern0pt}\isactrlbold n\isavar{a}\ \isactrlbold {\isacharequal}{\kern0pt}\ \isactrlbold n\isavar{b}{\isacharparenright}{\kern0pt}}%
}%
\SNIP{Hybrids-Paper-Statements:thm:grk-codeval-N-eq+1-0}{%
\isakeywordONE{thm}\isamarkupfalse%
\ grk{\isacharunderscore}{\kern0pt}codeval{\isacharunderscore}{\kern0pt}N{\isacharunderscore}{\kern0pt}eq%
\isanewline%
}%
\SNIP{Hybrids-Paper-Statements:thm:grk-codeval-N-eq+1-1}{%
\isa{\isaconst{gml{\isacharunderscore}{\kern0pt}der}\ {\isacharparenleft}{\kern0pt}\isaconst{JElEq}\ {\isacharbrackleft}{\kern0pt}{\isacharbrackright}{\kern0pt}\ \isavar{a}\ \isavar{b}\ \isaconst{gmlNat}{\isacharparenright}{\kern0pt}\ {\isasymLongrightarrow}\ {\isasymexists}\isabound{n}{\isachardot}{\kern0pt}\ \isaconst{grk{\isacharunderscore}{\kern0pt}ent}\ {\isasymemptyset}\ {\isacharparenleft}{\kern0pt}\isaconst{cmVal}\ {\isacharparenleft}{\kern0pt}\isaconst{gmkC}\ {\isacharparenleft}{\kern0pt}\isaconst{gms{\isacharunderscore}{\kern0pt}erO}\ \isavar{a}{\isacharparenright}{\kern0pt}\ {\isacharbrackleft}{\kern0pt}{\isacharbrackright}{\kern0pt}{\isacharparenright}{\kern0pt}\ {\isacharparenleft}{\kern0pt}\isactrlbold n\isabound{n}{\isacharparenright}{\kern0pt}{\isacharparenright}{\kern0pt}\ {\isasymand}\ \isaconst{grk{\isacharunderscore}{\kern0pt}ent}\ {\isasymemptyset}\ {\isacharparenleft}{\kern0pt}\isaconst{cmVal}\ {\isacharparenleft}{\kern0pt}\isaconst{gmkC}\ {\isacharparenleft}{\kern0pt}\isaconst{gms{\isacharunderscore}{\kern0pt}erO}\ \isavar{b}{\isacharparenright}{\kern0pt}\ {\isacharbrackleft}{\kern0pt}{\isacharbrackright}{\kern0pt}{\isacharparenright}{\kern0pt}\ {\isacharparenleft}{\kern0pt}\isactrlbold n\isabound{n}{\isacharparenright}{\kern0pt}{\isacharparenright}{\kern0pt}}%
}%
\SNIP{Hybrids-Paper-Statements:thm:grk-codeval-N-eq-rga+1-0}{%
\isakeywordONE{thm}\isamarkupfalse%
\ grk{\isacharunderscore}{\kern0pt}codeval{\isacharunderscore}{\kern0pt}N{\isacharunderscore}{\kern0pt}eq{\isacharunderscore}{\kern0pt}rga%
\isanewline%
}%
\SNIP{Hybrids-Paper-Statements:thm:grk-codeval-N-eq-rga+1-1}{%
\isa{\isaconst{gml{\isacharunderscore}{\kern0pt}der}\ {\isacharparenleft}{\kern0pt}\isaconst{JElEq}\ {\isacharbrackleft}{\kern0pt}{\isacharbrackright}{\kern0pt}\ \isavar{a}\ \isavar{b}\ \isaconst{gmlNat}{\isacharparenright}{\kern0pt}\ {\isasymLongrightarrow}\ {\isasymexists}\isabound{n}{\isachardot}{\kern0pt}\ {\isasymemptyset}\ {\isasymturnstile}\ \isaconst{cmVal}\ {\isacharparenleft}{\kern0pt}\isaconst{gmkC}\ {\isacharparenleft}{\kern0pt}\isaconst{gms{\isacharunderscore}{\kern0pt}erO}\ \isavar{a}{\isacharparenright}{\kern0pt}\ {\isacharbrackleft}{\kern0pt}{\isacharbrackright}{\kern0pt}{\isacharparenright}{\kern0pt}\ {\isacharparenleft}{\kern0pt}\isactrlbold n\isabound{n}{\isacharparenright}{\kern0pt}\ {\isasymand}\ {\isasymemptyset}\ {\isasymturnstile}\ \isaconst{cmVal}\ {\isacharparenleft}{\kern0pt}\isaconst{gmkC}\ {\isacharparenleft}{\kern0pt}\isaconst{gms{\isacharunderscore}{\kern0pt}erO}\ \isavar{b}{\isacharparenright}{\kern0pt}\ {\isacharbrackleft}{\kern0pt}{\isacharbrackright}{\kern0pt}{\isacharparenright}{\kern0pt}\ {\isacharparenleft}{\kern0pt}\isactrlbold n\isabound{n}{\isacharparenright}{\kern0pt}}%
}%
\SNIP{Hybrids-Paper-Statements:thm:grk-curryN-eq+1-0}{%
\isakeywordONE{thm}\isamarkupfalse%
\ grk{\isacharunderscore}{\kern0pt}curryN{\isacharunderscore}{\kern0pt}eq%
\isanewline%
}%
\SNIP{Hybrids-Paper-Statements:thm:grk-curryN-eq+1-1}{%
\isa{\isaconst{grk{\isacharunderscore}{\kern0pt}curryN}\ \isavar{D}\ \isavar{n}\ {\isacharequal}{\kern0pt}\ \isaconst{sri{\isacharunderscore}{\kern0pt}host{\isachardot}{\kern0pt}grk{\isacharunderscore}{\kern0pt}cfix}\ \isaconst{grk{\isacharunderscore}{\kern0pt}ar}\ {\isacharparenleft}{\kern0pt}\isaconst{grk{\isacharunderscore}{\kern0pt}enc}\ {\isacharparenleft}{\kern0pt}\isavar{D}{\isacharcomma}{\kern0pt}\ \isavar{n}{\isacharparenright}{\kern0pt}{\isacharparenright}{\kern0pt}}%
}%
\SNIP{Hybrids-Paper-Statements:thm:grk-curry-N0+1-0}{%
\isakeywordONE{thm}\isamarkupfalse%
\ grk{\isacharunderscore}{\kern0pt}curry{\isacharunderscore}{\kern0pt}N{\isadigit{0}}%
\isanewline%
}%
\SNIP{Hybrids-Paper-Statements:thm:grk-curry-N0+1-1}{%
\isa{\isaconst{grk{\isacharunderscore}{\kern0pt}curry}\ \isavar{D}\ {\isacharequal}{\kern0pt}\ \isaconst{grk{\isacharunderscore}{\kern0pt}curryN}\ \isavar{D}\ {\isadigit{0}}}%
}%
\SNIP{Hybrids-Paper-Statements:thm:grk-curry-elim+1-0}{%
\isakeywordONE{thm}\isamarkupfalse%
\ grk{\isacharunderscore}{\kern0pt}curry{\isacharunderscore}{\kern0pt}elim%
\isanewline%
}%
\SNIP{Hybrids-Paper-Statements:thm:grk-curry-elim+1-1}{%
\isa{\isaconst{grk{\isacharunderscore}{\kern0pt}ent}\ {\isacharparenleft}{\kern0pt}\isaconst{rim{\isacharunderscore}{\kern0pt}hyp}\ \isaconst{grk{\isacharunderscore}{\kern0pt}imp}\ \isavar{D}\ \isaconst{gmsV}\ {\isacharbrackleft}{\kern0pt}{\isacharbrackright}{\kern0pt}\ {\isacharparenleft}{\kern0pt}\isaconst{grk{\isacharunderscore}{\kern0pt}curry}\ \isavar{D}{\isacharparenright}{\kern0pt}\ {\isacharparenleft}{\kern0pt}\isaconst{grk{\isacharunderscore}{\kern0pt}curry}\ \isavar{D}{\isacharparenright}{\kern0pt}\ {\isacharparenleft}{\kern0pt}\isaconst{grk{\isacharunderscore}{\kern0pt}curry}\ \isavar{D}{\isacharparenright}{\kern0pt}\ {\isasymtriangleright}\ \isaconst{grk{\isacharunderscore}{\kern0pt}curry}\ \isavar{D}\ {\isasymtriangleright}\ \isavar{{\isasymGamma}}{\isacharparenright}{\kern0pt}\ {\isacharparenleft}{\kern0pt}\isactrlbold {\isadigit{0}}\ \isactrlbold {\isacharequal}{\kern0pt}\ \isactrlbold n{\isadigit{1}}{\isacharparenright}{\kern0pt}}%
}%
\SNIP{Hybrids-Paper-Statements:thm:grk-curry-independent+1-0}{%
\isakeywordONE{thm}\isamarkupfalse%
\ grk{\isacharunderscore}{\kern0pt}curry{\isacharunderscore}{\kern0pt}independent%
\isanewline%
}%
\SNIP{Hybrids-Paper-Statements:thm:grk-curry-independent+1-1}{%
\isa{{\isasymnot}\ \isaconst{grk{\isacharunderscore}{\kern0pt}ent}\ {\isasymemptyset}\ {\isacharparenleft}{\kern0pt}\isaconst{grk{\isacharunderscore}{\kern0pt}curry}\ \isavar{D}{\isacharparenright}{\kern0pt}\isasep\isanewline%
}%
\SNIP{Hybrids-Paper-Statements:thm:grk-curry-independent+1-2}{%
{\isasymnot}\ \isaconst{grk{\isacharunderscore}{\kern0pt}ent}\ {\isasymemptyset}\ {\isacharparenleft}{\kern0pt}\isactrlbold {\isasymnot}\isaconst{grk{\isacharunderscore}{\kern0pt}curry}\ \isavar{D}{\isacharparenright}{\kern0pt}}%
}%
\SNIP{Hybrids-Paper-Statements:thm:grk-dperN-val+1-0}{%
\isakeywordONE{thm}\isamarkupfalse%
\ grk{\isacharunderscore}{\kern0pt}dperN{\isacharunderscore}{\kern0pt}val%
\isanewline%
}%
\SNIP{Hybrids-Paper-Statements:thm:grk-dperN-val+1-1}{%
\isa{\isaconst{grk{\isacharunderscore}{\kern0pt}ent}\ {\isasymemptyset}\ {\isacharparenleft}{\kern0pt}\isaconst{dper}\ \isaconst{DN}\ \isavar{c}\ \isavar{d}{\isacharparenright}{\kern0pt}\ {\isasymLongrightarrow}\ {\isasymexists}\isabound{n}{\isachardot}{\kern0pt}\ \isaconst{grk{\isacharunderscore}{\kern0pt}ent}\ {\isasymemptyset}\ {\isacharparenleft}{\kern0pt}\isaconst{cmVal}\ \isavar{c}\ {\isacharparenleft}{\kern0pt}\isactrlbold n\isabound{n}{\isacharparenright}{\kern0pt}{\isacharparenright}{\kern0pt}\ {\isasymand}\ \isaconst{grk{\isacharunderscore}{\kern0pt}ent}\ {\isasymemptyset}\ {\isacharparenleft}{\kern0pt}\isaconst{cmVal}\ \isavar{d}\ {\isacharparenleft}{\kern0pt}\isactrlbold n\isabound{n}{\isacharparenright}{\kern0pt}{\isacharparenright}{\kern0pt}}%
}%
\SNIP{Hybrids-Paper-Statements:thm:grk-embed+1-0}{%
\isakeywordONE{thm}\isamarkupfalse%
\ grk{\isacharunderscore}{\kern0pt}embed%
\isanewline%
}%
\SNIP{Hybrids-Paper-Statements:thm:grk-embed+1-1}{%
\isa{\isavar{{\isasymGamma}}\ {\isasymturnstile}\ \isavar{c}\ {\isasymLongrightarrow}\ \isaconst{grk{\isacharunderscore}{\kern0pt}ent}\ \isavar{{\isasymGamma}}\ \isavar{c}}%
}%
\SNIP{Hybrids-Paper-Statements:thm:grk-ex-PiPi-unfold+1-0}{%
\isakeywordONE{thm}\isamarkupfalse%
\ grk{\isacharunderscore}{\kern0pt}ex{\isacharunderscore}{\kern0pt}PiPi{\isacharunderscore}{\kern0pt}unfold%
\isanewline%
}%
\SNIP{Hybrids-Paper-Statements:thm:grk-ex-PiPi-unfold+1-1}{%
\isa{\isaconst{rim{\isacharunderscore}{\kern0pt}per}\ \isaconst{grk{\isacharunderscore}{\kern0pt}imp}\ {\isacharparenleft}{\kern0pt}\isaconst{gmsPi}\ {\isacharparenleft}{\kern0pt}\isaconst{gmsPi}\ \isaconst{gmsNat}\ \isaconst{gmsNat}{\isacharparenright}{\kern0pt}\ \isaconst{gmsNat}{\isacharparenright}{\kern0pt}\ \isaconst{gmsV}\ {\isacharbrackleft}{\kern0pt}{\isacharbrackright}{\kern0pt}\ \isavar{z}\ \isavar{z{\isacharprime}{\kern0pt}}\ {\isacharequal}{\kern0pt}\ \isaconst{allq}\ {\isacharparenleft}{\kern0pt}\isaconst{allq}\ {\isacharparenleft}{\kern0pt}\isaconst{allq}\ {\isacharparenleft}{\kern0pt}\isaconst{sri{\isacharunderscore}{\kern0pt}tab{\isachardot}{\kern0pt}sri{\isacharunderscore}{\kern0pt}F}\ {\isacharparenleft}{\kern0pt}\isaconst{grk{\isacharunderscore}{\kern0pt}enc}\ {\isacharparenleft}{\kern0pt}\isaconst{gmsPi}\ \isaconst{gmsNat}\ \isaconst{gmsNat}{\isacharcomma}{\kern0pt}\ {\isadigit{0}}{\isacharparenright}{\kern0pt}{\isacharparenright}{\kern0pt}\ {\isacharbrackleft}{\kern0pt}\isaconst{trmVar}\ {\isadigit{2}}{\isacharcomma}{\kern0pt}\ \isaconst{trmVar}\ {\isadigit{1}}{\isacharcomma}{\kern0pt}\ \isactrlbold v\isactrlsub {\isadigit{0}}{\isacharbrackright}{\kern0pt}\ {\isacharparenleft}{\kern0pt}\isaconst{dper}\ \isaconst{DN}\ {\isacharparenleft}{\kern0pt}\isaconst{cmApp}\ {\isacharparenleft}{\kern0pt}\isaconst{lift}\ {\isadigit{0}}\ {\isadigit{3}}\ \isavar{z}{\isacharparenright}{\kern0pt}\ {\isacharparenleft}{\kern0pt}\isaconst{trmVar}\ {\isadigit{2}}{\isacharparenright}{\kern0pt}{\isacharparenright}{\kern0pt}\ {\isacharparenleft}{\kern0pt}\isaconst{cmApp}\ {\isacharparenleft}{\kern0pt}\isaconst{lift}\ {\isadigit{0}}\ {\isadigit{3}}\ \isavar{z{\isacharprime}{\kern0pt}}{\isacharparenright}{\kern0pt}\ {\isacharparenleft}{\kern0pt}\isaconst{trmVar}\ {\isadigit{1}}{\isacharparenright}{\kern0pt}{\isacharparenright}{\kern0pt}{\isacharparenright}{\kern0pt}{\isacharparenright}{\kern0pt}{\isacharparenright}{\kern0pt}{\isacharparenright}{\kern0pt}}%
}%
\SNIP{Hybrids-Paper-Statements:thm:grk-ex-ante+1-0}{%
\isakeywordONE{thm}\isamarkupfalse%
\ grk{\isacharunderscore}{\kern0pt}ex{\isacharunderscore}{\kern0pt}ante%
\isanewline%
}%
\SNIP{Hybrids-Paper-Statements:thm:grk-ex-ante+1-1}{%
\isa{\isaconst{grk{\isacharunderscore}{\kern0pt}ante}\ {\isacharparenleft}{\kern0pt}\isaconst{grk{\isacharunderscore}{\kern0pt}enc}\ {\isacharparenleft}{\kern0pt}\isaconst{gmsPi}\ \isaconst{gmsNat}\ \isaconst{gmsNat}{\isacharcomma}{\kern0pt}\ {\isadigit{0}}{\isacharparenright}{\kern0pt}{\isacharparenright}{\kern0pt}\ {\isacharbrackleft}{\kern0pt}\isavar{x}{\isacharcomma}{\kern0pt}\ \isavar{x{\isacharprime}{\kern0pt}}{\isacharcomma}{\kern0pt}\ \isavar{w}{\isacharbrackright}{\kern0pt}\ {\isacharequal}{\kern0pt}\ \isaconst{rim{\isacharunderscore}{\kern0pt}per}\ \isaconst{grk{\isacharunderscore}{\kern0pt}imp}\ {\isacharparenleft}{\kern0pt}\isaconst{gmsPi}\ \isaconst{gmsNat}\ \isaconst{gmsNat}{\isacharparenright}{\kern0pt}\ \isaconst{gmsV}\ {\isacharbrackleft}{\kern0pt}{\isacharbrackright}{\kern0pt}\ \isavar{x}\ \isavar{x{\isacharprime}{\kern0pt}}}%
}%
\SNIP{Hybrids-Paper-Statements:thm:grk-ex-app-read+1-0}{%
\isakeywordONE{thm}\isamarkupfalse%
\ grk{\isacharunderscore}{\kern0pt}ex{\isacharunderscore}{\kern0pt}app{\isacharunderscore}{\kern0pt}read%
\isanewline%
}%
\SNIP{Hybrids-Paper-Statements:thm:grk-ex-app-read+1-1}{%
\isa{\isaconst{grk{\isacharunderscore}{\kern0pt}ent}\ {\isasymemptyset}\ {\isacharparenleft}{\kern0pt}\isaconst{dper}\ \isaconst{DN}\ {\isacharparenleft}{\kern0pt}\isaconst{cmApp}\ {\isacharparenleft}{\kern0pt}\isaconst{gmkC}\ {\isacharparenleft}{\kern0pt}\isaconst{gms{\isacharunderscore}{\kern0pt}erO}\ \isaconst{grk{\isacharunderscore}{\kern0pt}ex{\isacharunderscore}{\kern0pt}A{\isadigit{0}}}{\isacharparenright}{\kern0pt}\ {\isacharbrackleft}{\kern0pt}{\isacharbrackright}{\kern0pt}{\isacharparenright}{\kern0pt}\ {\isacharparenleft}{\kern0pt}\isaconst{gmkC}\ {\isacharparenleft}{\kern0pt}\isaconst{gms{\isacharunderscore}{\kern0pt}erO}\ \isaconst{grk{\isacharunderscore}{\kern0pt}ex{\isacharunderscore}{\kern0pt}id}{\isacharparenright}{\kern0pt}\ {\isacharbrackleft}{\kern0pt}{\isacharbrackright}{\kern0pt}{\isacharparenright}{\kern0pt}{\isacharparenright}{\kern0pt}\ {\isacharparenleft}{\kern0pt}\isaconst{cmApp}\ {\isacharparenleft}{\kern0pt}\isaconst{gmkC}\ {\isacharparenleft}{\kern0pt}\isaconst{gms{\isacharunderscore}{\kern0pt}erO}\ \isaconst{grk{\isacharunderscore}{\kern0pt}ex{\isacharunderscore}{\kern0pt}A{\isadigit{0}}}{\isacharparenright}{\kern0pt}\ {\isacharbrackleft}{\kern0pt}{\isacharbrackright}{\kern0pt}{\isacharparenright}{\kern0pt}\ {\isacharparenleft}{\kern0pt}\isaconst{gmkC}\ {\isacharparenleft}{\kern0pt}\isaconst{gms{\isacharunderscore}{\kern0pt}erO}\ \isaconst{grk{\isacharunderscore}{\kern0pt}ex{\isacharunderscore}{\kern0pt}id}{\isacharparenright}{\kern0pt}\ {\isacharbrackleft}{\kern0pt}{\isacharbrackright}{\kern0pt}{\isacharparenright}{\kern0pt}{\isacharparenright}{\kern0pt}{\isacharparenright}{\kern0pt}}%
}%
\SNIP{Hybrids-Paper-Statements:thm:grk-ex-app-val+1-0}{%
\isakeywordONE{thm}\isamarkupfalse%
\ grk{\isacharunderscore}{\kern0pt}ex{\isacharunderscore}{\kern0pt}app{\isacharunderscore}{\kern0pt}val%
\isanewline%
}%
\SNIP{Hybrids-Paper-Statements:thm:grk-ex-app-val+1-1}{%
\isa{{\isasymemptyset}\ {\isasymturnstile}\ \isaconst{cmVal}\ {\isacharparenleft}{\kern0pt}\isaconst{gmkC}\ {\isacharparenleft}{\kern0pt}\isaconst{gms{\isacharunderscore}{\kern0pt}erO}\ {\isacharparenleft}{\kern0pt}\isaconst{gmlApp}\ \isaconst{grk{\isacharunderscore}{\kern0pt}ex{\isacharunderscore}{\kern0pt}A{\isadigit{0}}}\ \isaconst{grk{\isacharunderscore}{\kern0pt}ex{\isacharunderscore}{\kern0pt}id}{\isacharparenright}{\kern0pt}{\isacharparenright}{\kern0pt}\ {\isacharbrackleft}{\kern0pt}{\isacharbrackright}{\kern0pt}{\isacharparenright}{\kern0pt}\ \isactrlbold {\isadigit{0}}}%
}%
\SNIP{Hybrids-Paper-Statements:thm:grk-ex-levels+1-0}{%
\isakeywordONE{thm}\isamarkupfalse%
\ grk{\isacharunderscore}{\kern0pt}ex{\isacharunderscore}{\kern0pt}levels%
\isanewline%
}%
\SNIP{Hybrids-Paper-Statements:thm:grk-ex-levels+1-1}{%
\isa{\isaconst{grk{\isacharunderscore}{\kern0pt}lv}\ {\isacharparenleft}{\kern0pt}\isaconst{grk{\isacharunderscore}{\kern0pt}enc}\ {\isacharparenleft}{\kern0pt}\isaconst{gmsPi}\ \isaconst{gmsNat}\ \isaconst{gmsNat}{\isacharcomma}{\kern0pt}\ {\isadigit{0}}{\isacharparenright}{\kern0pt}{\isacharparenright}{\kern0pt}\ {\isacharequal}{\kern0pt}\ {\isadigit{3}}\isasep\isanewline%
}%
\SNIP{Hybrids-Paper-Statements:thm:grk-ex-levels+1-2}{%
\isaconst{grk{\isacharunderscore}{\kern0pt}lv}\ {\isacharparenleft}{\kern0pt}\isaconst{grk{\isacharunderscore}{\kern0pt}enc}\ {\isacharparenleft}{\kern0pt}\isaconst{gmsNat}{\isacharcomma}{\kern0pt}\ {\isadigit{0}}{\isacharparenright}{\kern0pt}{\isacharparenright}{\kern0pt}\ {\isacharequal}{\kern0pt}\ {\isadigit{1}}}%
}%
\SNIP{Hybrids-Paper-Statements:thm:grk-fin0-E0+1-0}{%
\isakeywordONE{thm}\isamarkupfalse%
\ grk{\isacharunderscore}{\kern0pt}fin{\isadigit{0}}{\isacharunderscore}{\kern0pt}E{\isadigit{0}}%
\isanewline%
}%
\SNIP{Hybrids-Paper-Statements:thm:grk-fin0-E0+1-1}{%
\isa{{\isasymlbrakk}\isaconst{grk{\isacharunderscore}{\kern0pt}ent}\ \isavar{{\isasymTheta}}\ {\isacharparenleft}{\kern0pt}\isaconst{rim{\isacharunderscore}{\kern0pt}per}\ \isaconst{grk{\isacharunderscore}{\kern0pt}imp}\ {\isacharparenleft}{\kern0pt}\isaconst{gmsFin}\ {\isadigit{0}}{\isacharparenright}{\kern0pt}\ \isavar{{\isasymtau}}\ \isavar{{\isasymrho}}\ \isavar{z}\ \isavar{z{\isacharprime}{\kern0pt}}{\isacharparenright}{\kern0pt}{\isacharsemicolon}{\kern0pt}\ \isaconst{grk{\isacharunderscore}{\kern0pt}ent}\ \isavar{{\isasymTheta}}\ {\isacharparenleft}{\kern0pt}\isavar{z}\ \isactrlbold N{\isacharparenright}{\kern0pt}{\isacharsemicolon}{\kern0pt}\ \isaconst{grk{\isacharunderscore}{\kern0pt}ent}\ \isavar{{\isasymTheta}}\ {\isacharparenleft}{\kern0pt}\isavar{z{\isacharprime}{\kern0pt}}\ \isactrlbold N{\isacharparenright}{\kern0pt}{\isacharsemicolon}{\kern0pt}\ \isaconst{wftx}\ \isaconst{grk{\isacharunderscore}{\kern0pt}E}\ \isavar{c}{\isasymrbrakk}\ {\isasymLongrightarrow}\ \isaconst{grk{\isacharunderscore}{\kern0pt}ent}\ \isavar{{\isasymTheta}}\ \isavar{c}}%
}%
\SNIP{Hybrids-Paper-Statements:thm:grk-imp-E+1-0}{%
\isakeywordONE{thm}\isamarkupfalse%
\ grk{\isacharunderscore}{\kern0pt}imp{\isacharunderscore}{\kern0pt}E%
\isanewline%
}%
\SNIP{Hybrids-Paper-Statements:thm:grk-imp-E+1-1}{%
\isa{{\isasymlbrakk}\isaconst{grk{\isacharunderscore}{\kern0pt}ent}\ \isavar{{\isasymGamma}}\ {\isacharparenleft}{\kern0pt}\isaconst{grk{\isacharunderscore}{\kern0pt}imp}\ \isavar{D}\ \isavar{x}\ \isavar{x{\isacharprime}{\kern0pt}}\ \isavar{w}\ \isavar{es}\ \isavar{b}{\isacharparenright}{\kern0pt}{\isacharsemicolon}{\kern0pt}\ \isaconst{grk{\isacharunderscore}{\kern0pt}ent}\ \isavar{{\isasymGamma}}\ {\isacharparenleft}{\kern0pt}\isaconst{rim{\isacharunderscore}{\kern0pt}hyp}\ \isaconst{grk{\isacharunderscore}{\kern0pt}imp}\ \isavar{D}\ \isaconst{gmsV}\ \isavar{es}\ \isavar{x}\ \isavar{x{\isacharprime}{\kern0pt}}\ \isavar{w}{\isacharparenright}{\kern0pt}{\isasymrbrakk}\ {\isasymLongrightarrow}\ \isaconst{grk{\isacharunderscore}{\kern0pt}ent}\ \isavar{{\isasymGamma}}\ \isavar{b}}%
}%
\SNIP{Hybrids-Paper-Statements:thm:grk-imp-F+1-0}{%
\isakeywordONE{thm}\isamarkupfalse%
\ grk{\isacharunderscore}{\kern0pt}imp{\isacharunderscore}{\kern0pt}F%
\isanewline%
}%
\SNIP{Hybrids-Paper-Statements:thm:grk-imp-F+1-1}{%
\isa{\isaconst{grk{\isacharunderscore}{\kern0pt}imp}\ \isavar{D}\ \isavar{x}\ \isavar{x{\isacharprime}{\kern0pt}}\ \isavar{w}\ \isavar{es}\ \isavar{b}\ {\isacharequal}{\kern0pt}\ \isaconst{sri{\isacharunderscore}{\kern0pt}tab{\isachardot}{\kern0pt}sri{\isacharunderscore}{\kern0pt}F}\ {\isacharparenleft}{\kern0pt}\isaconst{grk{\isacharunderscore}{\kern0pt}enc}\ {\isacharparenleft}{\kern0pt}\isavar{D}{\isacharcomma}{\kern0pt}\ \isaconst{length}\ \isavar{es}{\isacharparenright}{\kern0pt}{\isacharparenright}{\kern0pt}\ {\isacharparenleft}{\kern0pt}\isavar{x}\ {\isacharhash}{\kern0pt}\ \isavar{x{\isacharprime}{\kern0pt}}\ {\isacharhash}{\kern0pt}\ \isavar{w}\ {\isacharhash}{\kern0pt}\ \isavar{es}{\isacharparenright}{\kern0pt}\ \isavar{b}}%
}%
\SNIP{Hybrids-Paper-Statements:thm:grk-imp-I+1-0}{%
\isakeywordONE{thm}\isamarkupfalse%
\ grk{\isacharunderscore}{\kern0pt}imp{\isacharunderscore}{\kern0pt}I%
\isanewline%
}%
\SNIP{Hybrids-Paper-Statements:thm:grk-imp-I+1-1}{%
\isa{{\isasymlbrakk}\isaconst{grk{\isacharunderscore}{\kern0pt}ent}\ \isavar{{\isasymGamma}}\ {\isacharparenleft}{\kern0pt}\isavar{x}\ \isactrlbold N{\isacharparenright}{\kern0pt}{\isacharsemicolon}{\kern0pt}\ \isaconst{grk{\isacharunderscore}{\kern0pt}ent}\ \isavar{{\isasymGamma}}\ {\isacharparenleft}{\kern0pt}\isavar{x{\isacharprime}{\kern0pt}}\ \isactrlbold N{\isacharparenright}{\kern0pt}{\isacharsemicolon}{\kern0pt}\ \isaconst{grk{\isacharunderscore}{\kern0pt}ent}\ \isavar{{\isasymGamma}}\ {\isacharparenleft}{\kern0pt}\isavar{w}\ \isactrlbold N{\isacharparenright}{\kern0pt}{\isacharsemicolon}{\kern0pt}\ {\isasymforall}\isabound{e}{\isasymin}\isaconst{set}\ \isavar{es}{\isachardot}{\kern0pt}\ \isaconst{grk{\isacharunderscore}{\kern0pt}ent}\ \isavar{{\isasymGamma}}\ {\isacharparenleft}{\kern0pt}\isabound{e}\ \isactrlbold N{\isacharparenright}{\kern0pt}{\isacharsemicolon}{\kern0pt}\ \isaconst{grk{\isacharunderscore}{\kern0pt}ent}\ {\isacharparenleft}{\kern0pt}\isaconst{rim{\isacharunderscore}{\kern0pt}hyp}\ \isaconst{grk{\isacharunderscore}{\kern0pt}imp}\ \isavar{D}\ \isaconst{gmsV}\ \isavar{es}\ \isavar{x}\ \isavar{x{\isacharprime}{\kern0pt}}\ \isavar{w}\ {\isasymtriangleright}\ \isavar{{\isasymGamma}}{\isacharparenright}{\kern0pt}\ \isavar{b}{\isasymrbrakk}\ {\isasymLongrightarrow}\ \isaconst{grk{\isacharunderscore}{\kern0pt}ent}\ \isavar{{\isasymGamma}}\ {\isacharparenleft}{\kern0pt}\isaconst{grk{\isacharunderscore}{\kern0pt}imp}\ \isavar{D}\ \isavar{x}\ \isavar{x{\isacharprime}{\kern0pt}}\ \isavar{w}\ \isavar{es}\ \isavar{b}{\isacharparenright}{\kern0pt}}%
}%
\SNIP{Hybrids-Paper-Statements:thm:grk-imp-S+1-0}{%
\isakeywordONE{thm}\isamarkupfalse%
\ grk{\isacharunderscore}{\kern0pt}imp{\isacharunderscore}{\kern0pt}S%
\isanewline%
}%
\SNIP{Hybrids-Paper-Statements:thm:grk-imp-S+1-1}{%
\isa{\isaconst{rim{\isacharunderscore}{\kern0pt}impS}\ \isaconst{grk{\isacharunderscore}{\kern0pt}imp}}%
}%
\SNIP{Hybrids-Paper-Statements:thm:grk-imp-W+1-0}{%
\isakeywordONE{thm}\isamarkupfalse%
\ grk{\isacharunderscore}{\kern0pt}imp{\isacharunderscore}{\kern0pt}W%
\isanewline%
}%
\SNIP{Hybrids-Paper-Statements:thm:grk-imp-W+1-1}{%
\isa{{\isasymlbrakk}\isaconst{wftx}\ \isaconst{grk{\isacharunderscore}{\kern0pt}E}\ \isavar{x}{\isacharsemicolon}{\kern0pt}\ \isaconst{wftx}\ \isaconst{grk{\isacharunderscore}{\kern0pt}E}\ \isavar{x{\isacharprime}{\kern0pt}}{\isacharsemicolon}{\kern0pt}\ \isaconst{wftx}\ \isaconst{grk{\isacharunderscore}{\kern0pt}E}\ \isavar{w}{\isacharsemicolon}{\kern0pt}\ {\isasymforall}\isabound{e}{\isasymin}\isaconst{set}\ \isavar{es}{\isachardot}{\kern0pt}\ \isaconst{wftx}\ \isaconst{grk{\isacharunderscore}{\kern0pt}E}\ \isabound{e}{\isacharsemicolon}{\kern0pt}\ \isaconst{wftx}\ \isaconst{grk{\isacharunderscore}{\kern0pt}E}\ \isavar{b}{\isasymrbrakk}\ {\isasymLongrightarrow}\ \isaconst{wftx}\ \isaconst{grk{\isacharunderscore}{\kern0pt}E}\ {\isacharparenleft}{\kern0pt}\isaconst{grk{\isacharunderscore}{\kern0pt}imp}\ \isavar{D}\ \isavar{x}\ \isavar{x{\isacharprime}{\kern0pt}}\ \isavar{w}\ \isavar{es}\ \isavar{b}{\isacharparenright}{\kern0pt}}%
}%
\SNIP{Hybrids-Paper-Statements:thm:grk-imp-impX+1-0}{%
\isakeywordONE{thm}\isamarkupfalse%
\ grk{\isacharunderscore}{\kern0pt}imp{\isacharunderscore}{\kern0pt}impX%
\isanewline%
}%
\SNIP{Hybrids-Paper-Statements:thm:grk-imp-impX+1-1}{%
\isa{\isaconst{grk{\isacharunderscore}{\kern0pt}imp}\ \isavar{D}\ \isavar{x}\ \isavar{x{\isacharprime}{\kern0pt}}\ \isavar{w}\ \isavar{es}\ \isavar{b}\ {\isacharequal}{\kern0pt}\ \isaconst{rim{\isacharunderscore}{\kern0pt}impX}\ {\isacharparenleft}{\kern0pt}{\isasymlambda}\isabound{D{\isacharprime}{\kern0pt}}{\isachardot}{\kern0pt}\ \isaconst{grk{\isacharunderscore}{\kern0pt}enc}\ {\isacharparenleft}{\kern0pt}\isabound{D{\isacharprime}{\kern0pt}}{\isacharcomma}{\kern0pt}\ \isaconst{length}\ \isavar{es}{\isacharparenright}{\kern0pt}{\isacharparenright}{\kern0pt}\ \isavar{D}\ \isavar{x}\ \isavar{x{\isacharprime}{\kern0pt}}\ \isavar{w}\ \isavar{es}\ \isavar{b}}%
}%
\SNIP{Hybrids-Paper-Statements:thm:grk-imp-ok+1-0}{%
\isakeywordONE{thm}\isamarkupfalse%
\ grk{\isacharunderscore}{\kern0pt}imp{\isacharunderscore}{\kern0pt}ok%
\isanewline%
}%
\SNIP{Hybrids-Paper-Statements:thm:grk-imp-ok+1-1}{%
\isa{{\isasymlbrakk}\isaconst{rim{\isacharunderscore}{\kern0pt}tsz}\ \isavar{D}\ {\isacharless}{\kern0pt}\ \isavar{L}{\isacharsemicolon}{\kern0pt}\ \isaconst{sri{\isacharunderscore}{\kern0pt}ok}\ \isaconst{grk{\isacharunderscore}{\kern0pt}E}\ {\isacharparenleft}{\kern0pt}{\isasymlambda}\isabound{j}{\isachardot}{\kern0pt}\ \isaconst{grk{\isacharunderscore}{\kern0pt}lv}\ \isabound{j}\ {\isacharless}{\kern0pt}\ \isavar{L}{\isacharparenright}{\kern0pt}\ \isavar{x}{\isacharsemicolon}{\kern0pt}\ \isaconst{sri{\isacharunderscore}{\kern0pt}ok}\ \isaconst{grk{\isacharunderscore}{\kern0pt}E}\ {\isacharparenleft}{\kern0pt}{\isasymlambda}\isabound{j}{\isachardot}{\kern0pt}\ \isaconst{grk{\isacharunderscore}{\kern0pt}lv}\ \isabound{j}\ {\isacharless}{\kern0pt}\ \isavar{L}{\isacharparenright}{\kern0pt}\ \isavar{x{\isacharprime}{\kern0pt}}{\isacharsemicolon}{\kern0pt}\ \isaconst{sri{\isacharunderscore}{\kern0pt}ok}\ \isaconst{grk{\isacharunderscore}{\kern0pt}E}\ {\isacharparenleft}{\kern0pt}{\isasymlambda}\isabound{j}{\isachardot}{\kern0pt}\ \isaconst{grk{\isacharunderscore}{\kern0pt}lv}\ \isabound{j}\ {\isacharless}{\kern0pt}\ \isavar{L}{\isacharparenright}{\kern0pt}\ \isavar{w}{\isacharsemicolon}{\kern0pt}\ {\isasymforall}\isabound{e}{\isasymin}\isaconst{set}\ \isavar{es}{\isachardot}{\kern0pt}\ \isaconst{sri{\isacharunderscore}{\kern0pt}ok}\ \isaconst{grk{\isacharunderscore}{\kern0pt}E}\ {\isacharparenleft}{\kern0pt}{\isasymlambda}\isabound{j}{\isachardot}{\kern0pt}\ \isaconst{grk{\isacharunderscore}{\kern0pt}lv}\ \isabound{j}\ {\isacharless}{\kern0pt}\ \isavar{L}{\isacharparenright}{\kern0pt}\ \isabound{e}{\isacharsemicolon}{\kern0pt}\ \isaconst{sri{\isacharunderscore}{\kern0pt}ok}\ \isaconst{grk{\isacharunderscore}{\kern0pt}E}\ {\isacharparenleft}{\kern0pt}{\isasymlambda}\isabound{j}{\isachardot}{\kern0pt}\ \isaconst{grk{\isacharunderscore}{\kern0pt}lv}\ \isabound{j}\ {\isacharless}{\kern0pt}\ \isavar{L}{\isacharparenright}{\kern0pt}\ \isavar{b}{\isasymrbrakk}\ {\isasymLongrightarrow}\ \isaconst{sri{\isacharunderscore}{\kern0pt}ok}\ \isaconst{grk{\isacharunderscore}{\kern0pt}E}\ {\isacharparenleft}{\kern0pt}{\isasymlambda}\isabound{j}{\isachardot}{\kern0pt}\ \isaconst{grk{\isacharunderscore}{\kern0pt}lv}\ \isabound{j}\ {\isacharless}{\kern0pt}\ \isavar{L}{\isacharparenright}{\kern0pt}\ {\isacharparenleft}{\kern0pt}\isaconst{grk{\isacharunderscore}{\kern0pt}imp}\ \isavar{D}\ \isavar{x}\ \isavar{x{\isacharprime}{\kern0pt}}\ \isavar{w}\ \isavar{es}\ \isavar{b}{\isacharparenright}{\kern0pt}}%
}%
\SNIP{Hybrids-Paper-Statements:thm:grk-pi-E0+1-0}{%
\isakeywordONE{thm}\isamarkupfalse%
\ grk{\isacharunderscore}{\kern0pt}pi{\isacharunderscore}{\kern0pt}E{\isadigit{0}}%
\isanewline%
}%
\SNIP{Hybrids-Paper-Statements:thm:grk-pi-E0+1-1}{%
\isa{{\isasymlbrakk}\isaconst{grk{\isacharunderscore}{\kern0pt}ent}\ \isavar{{\isasymTheta}}\ {\isacharparenleft}{\kern0pt}\isaconst{rim{\isacharunderscore}{\kern0pt}per}\ \isaconst{grk{\isacharunderscore}{\kern0pt}imp}\ {\isacharparenleft}{\kern0pt}\isaconst{gmsPi}\ \isavar{A}\ \isavar{B}{\isacharparenright}{\kern0pt}\ \isavar{{\isasymtau}}\ {\isacharbrackleft}{\kern0pt}{\isacharbrackright}{\kern0pt}\ \isavar{z}\ \isavar{z{\isacharprime}{\kern0pt}}{\isacharparenright}{\kern0pt}{\isacharsemicolon}{\kern0pt}\ \isaconst{grk{\isacharunderscore}{\kern0pt}ent}\ \isavar{{\isasymTheta}}\ {\isacharparenleft}{\kern0pt}\isaconst{rim{\isacharunderscore}{\kern0pt}per}\ \isaconst{grk{\isacharunderscore}{\kern0pt}imp}\ \isavar{A}\ \isavar{{\isasymtau}}\ {\isacharbrackleft}{\kern0pt}{\isacharbrackright}{\kern0pt}\ \isavar{x}\ \isavar{x{\isacharprime}{\kern0pt}}{\isacharparenright}{\kern0pt}{\isacharsemicolon}{\kern0pt}\ \isaconst{grk{\isacharunderscore}{\kern0pt}ent}\ \isavar{{\isasymTheta}}\ {\isacharparenleft}{\kern0pt}\isavar{x}\ \isactrlbold N{\isacharparenright}{\kern0pt}{\isacharsemicolon}{\kern0pt}\ \isaconst{grk{\isacharunderscore}{\kern0pt}ent}\ \isavar{{\isasymTheta}}\ {\isacharparenleft}{\kern0pt}\isavar{x{\isacharprime}{\kern0pt}}\ \isactrlbold N{\isacharparenright}{\kern0pt}{\isacharsemicolon}{\kern0pt}\ \isaconst{grk{\isacharunderscore}{\kern0pt}ent}\ \isavar{{\isasymTheta}}\ {\isacharparenleft}{\kern0pt}\isavar{z}\ \isactrlbold N{\isacharparenright}{\kern0pt}{\isacharsemicolon}{\kern0pt}\ \isaconst{grk{\isacharunderscore}{\kern0pt}ent}\ \isavar{{\isasymTheta}}\ {\isacharparenleft}{\kern0pt}\isavar{z{\isacharprime}{\kern0pt}}\ \isactrlbold N{\isacharparenright}{\kern0pt}{\isasymrbrakk}\ {\isasymLongrightarrow}\ \isaconst{grk{\isacharunderscore}{\kern0pt}ent}\ \isavar{{\isasymTheta}}\ {\isacharparenleft}{\kern0pt}\isaconst{rim{\isacharunderscore}{\kern0pt}per}\ \isaconst{grk{\isacharunderscore}{\kern0pt}imp}\ \isavar{B}\ {\isacharparenleft}{\kern0pt}\isaconst{gms{\isacharunderscore}{\kern0pt}upS}\ \isavar{{\isasymtau}}{\isacharparenright}{\kern0pt}\ {\isacharbrackleft}{\kern0pt}\isavar{x}{\isacharbrackright}{\kern0pt}\ {\isacharparenleft}{\kern0pt}\isaconst{cmApp}\ \isavar{z}\ \isavar{x}{\isacharparenright}{\kern0pt}\ {\isacharparenleft}{\kern0pt}\isaconst{cmApp}\ \isavar{z{\isacharprime}{\kern0pt}}\ \isavar{x{\isacharprime}{\kern0pt}}{\isacharparenright}{\kern0pt}{\isacharparenright}{\kern0pt}}%
}%
\SNIP{Hybrids-Paper-Statements:thm:grk-rep-slots+1-0}{%
\isakeywordONE{thm}\isamarkupfalse%
\ grk{\isacharunderscore}{\kern0pt}rep{\isacharunderscore}{\kern0pt}slots%
\isanewline%
}%
\SNIP{Hybrids-Paper-Statements:thm:grk-rep-slots+1-1}{%
\isa{\isaconst{replicate}\ {\isacharparenleft}{\kern0pt}\isaconst{grk{\isacharunderscore}{\kern0pt}ar}\ {\isacharparenleft}{\kern0pt}\isaconst{grk{\isacharunderscore}{\kern0pt}enc}\ {\isacharparenleft}{\kern0pt}\isavar{D}{\isacharcomma}{\kern0pt}\ \isavar{n}{\isacharparenright}{\kern0pt}{\isacharparenright}{\kern0pt}{\isacharparenright}{\kern0pt}\ \isavar{y}\ {\isacharequal}{\kern0pt}\ \isavar{y}\ {\isacharhash}{\kern0pt}\ \isavar{y}\ {\isacharhash}{\kern0pt}\ \isavar{y}\ {\isacharhash}{\kern0pt}\ \isaconst{replicate}\ \isavar{n}\ \isavar{y}}%
}%
\SNIP{Hybrids-Paper-Statements:thm:grk-sig-nind+1-0}{%
\isakeywordONE{thm}\isamarkupfalse%
\ grk{\isacharunderscore}{\kern0pt}sig{\isacharunderscore}{\kern0pt}nind%
\isanewline%
}%
\SNIP{Hybrids-Paper-Statements:thm:grk-sig-nind+1-1}{%
\isa{\isaconst{gcalc{\isacharunderscore}{\kern0pt}sig{\isacharunderscore}{\kern0pt}nind}\ {\isacharparenleft}{\kern0pt}\isaconst{wftx}\ \isaconst{grk{\isacharunderscore}{\kern0pt}E}{\isacharparenright}{\kern0pt}\ {\isacharparenleft}{\kern0pt}\isaconst{hstepx}\ \isaconst{grk{\isacharunderscore}{\kern0pt}E}{\isacharparenright}{\kern0pt}\ \isaconst{grk{\isacharunderscore}{\kern0pt}ent}}%
}%
\SNIP{Hybrids-Paper-Statements:thm:grk-sig-strip+1-0}{%
\isakeywordONE{thm}\isamarkupfalse%
\ grk{\isacharunderscore}{\kern0pt}sig{\isacharunderscore}{\kern0pt}strip%
\isanewline%
}%
\SNIP{Hybrids-Paper-Statements:thm:grk-sig-strip+1-1}{%
\isa{\isaconst{gcalc{\isacharunderscore}{\kern0pt}sig{\isacharunderscore}{\kern0pt}strip}\ {\isacharparenleft}{\kern0pt}\isaconst{wftx}\ \isaconst{grk{\isacharunderscore}{\kern0pt}E}{\isacharparenright}{\kern0pt}\ {\isacharparenleft}{\kern0pt}\isaconst{hstepx}\ \isaconst{grk{\isacharunderscore}{\kern0pt}E}{\isacharparenright}{\kern0pt}\ \isaconst{grk{\isacharunderscore}{\kern0pt}ent}}%
}%
\SNIP{Hybrids-Paper-Statements:thm:grk-tab-obtain+1-0}{%
\isakeywordONE{thm}\isamarkupfalse%
\ grk{\isacharunderscore}{\kern0pt}tab{\isacharunderscore}{\kern0pt}obtain%
\isanewline%
}%
\SNIP{Hybrids-Paper-Statements:thm:grk-tab-obtain+1-1}{%
\isa{{\isasymlbrakk}\isavar{k}\ {\isasymin}\ \isaconst{grk{\isacharunderscore}{\kern0pt}E}{\isacharsemicolon}{\kern0pt}\ \isaconst{length}\ \isavar{ts}\ {\isacharequal}{\kern0pt}\ \isaconst{grk{\isacharunderscore}{\kern0pt}ar}\ \isavar{k}{\isacharsemicolon}{\kern0pt}\ {\isasymAnd}\isabound{D}\ \isabound{x}\ \isabound{x{\isacharprime}{\kern0pt}}\ \isabound{w}\ \isabound{es}{\isachardot}{\kern0pt}\ {\isasymlbrakk}\isavar{k}\ {\isacharequal}{\kern0pt}\ \isaconst{grk{\isacharunderscore}{\kern0pt}enc}\ {\isacharparenleft}{\kern0pt}\isabound{D}{\isacharcomma}{\kern0pt}\ \isaconst{length}\ \isabound{es}{\isacharparenright}{\kern0pt}{\isacharsemicolon}{\kern0pt}\ \isavar{ts}\ {\isacharequal}{\kern0pt}\ \isabound{x}\ {\isacharhash}{\kern0pt}\ \isabound{x{\isacharprime}{\kern0pt}}\ {\isacharhash}{\kern0pt}\ \isabound{w}\ {\isacharhash}{\kern0pt}\ \isabound{es}{\isasymrbrakk}\ {\isasymLongrightarrow}\ \isavar{thesis}{\isasymrbrakk}\ {\isasymLongrightarrow}\ \isavar{thesis}}%
}%
\SNIP{Hybrids-Paper-Statements:thm:grk-total-fun+1-0}{%
\isakeywordONE{thm}\isamarkupfalse%
\ grk{\isacharunderscore}{\kern0pt}total{\isacharunderscore}{\kern0pt}fun%
\isanewline%
}%
\SNIP{Hybrids-Paper-Statements:thm:grk-total-fun+1-1}{%
\isa{\isaconst{gml{\isacharunderscore}{\kern0pt}der}\ {\isacharparenleft}{\kern0pt}\isaconst{JEl}\ {\isacharbrackleft}{\kern0pt}{\isacharbrackright}{\kern0pt}\ \isavar{f}\ \isaconst{gpg{\isacharunderscore}{\kern0pt}ctl{\isacharunderscore}{\kern0pt}PiNN}{\isacharparenright}{\kern0pt}\ {\isasymLongrightarrow}\ \isaconst{grk{\isacharunderscore}{\kern0pt}ent}\ {\isasymemptyset}\ {\isacharparenleft}{\kern0pt}\isaconst{dper}\ \isaconst{DN}\ {\isacharparenleft}{\kern0pt}\isaconst{cmApp}\ {\isacharparenleft}{\kern0pt}\isaconst{gmkC}\ {\isacharparenleft}{\kern0pt}\isaconst{gms{\isacharunderscore}{\kern0pt}erO}\ \isavar{f}{\isacharparenright}{\kern0pt}\ {\isacharbrackleft}{\kern0pt}{\isacharbrackright}{\kern0pt}{\isacharparenright}{\kern0pt}\ {\isacharparenleft}{\kern0pt}\isaconst{cmNum}\ {\isacharparenleft}{\kern0pt}\isactrlbold n\isavar{m}{\isacharparenright}{\kern0pt}{\isacharparenright}{\kern0pt}{\isacharparenright}{\kern0pt}\ {\isacharparenleft}{\kern0pt}\isaconst{cmApp}\ {\isacharparenleft}{\kern0pt}\isaconst{gmkC}\ {\isacharparenleft}{\kern0pt}\isaconst{gms{\isacharunderscore}{\kern0pt}erO}\ \isavar{f}{\isacharparenright}{\kern0pt}\ {\isacharbrackleft}{\kern0pt}{\isacharbrackright}{\kern0pt}{\isacharparenright}{\kern0pt}\ {\isacharparenleft}{\kern0pt}\isaconst{cmNum}\ {\isacharparenleft}{\kern0pt}\isactrlbold n\isavar{m}{\isacharparenright}{\kern0pt}{\isacharparenright}{\kern0pt}{\isacharparenright}{\kern0pt}{\isacharparenright}{\kern0pt}}%
}%
\SNIP{Hybrids-Paper-Statements:thm:grk-val-unique+1-0}{%
\isakeywordONE{thm}\isamarkupfalse%
\ grk{\isacharunderscore}{\kern0pt}val{\isacharunderscore}{\kern0pt}unique%
\isanewline%
}%
\SNIP{Hybrids-Paper-Statements:thm:grk-val-unique+1-1}{%
\isa{{\isasymlbrakk}\isaconst{grk{\isacharunderscore}{\kern0pt}ent}\ {\isasymemptyset}\ {\isacharparenleft}{\kern0pt}\isaconst{cmVal}\ {\isacharparenleft}{\kern0pt}\isaconst{gmkC}\ \isavar{t}\ {\isacharbrackleft}{\kern0pt}{\isacharbrackright}{\kern0pt}{\isacharparenright}{\kern0pt}\ {\isacharparenleft}{\kern0pt}\isactrlbold n\isavar{a}{\isacharparenright}{\kern0pt}{\isacharparenright}{\kern0pt}{\isacharsemicolon}{\kern0pt}\ \isaconst{grk{\isacharunderscore}{\kern0pt}ent}\ {\isasymemptyset}\ {\isacharparenleft}{\kern0pt}\isaconst{cmVal}\ {\isacharparenleft}{\kern0pt}\isaconst{gmkC}\ \isavar{t}\ {\isacharbrackleft}{\kern0pt}{\isacharbrackright}{\kern0pt}{\isacharparenright}{\kern0pt}\ {\isacharparenleft}{\kern0pt}\isactrlbold n\isavar{b}{\isacharparenright}{\kern0pt}{\isacharparenright}{\kern0pt}{\isasymrbrakk}\ {\isasymLongrightarrow}\ \isavar{a}\ {\isacharequal}{\kern0pt}\ \isavar{b}}%
}%
\SNIP{Hybrids-Paper-Statements:thm:n2pr-grk-anteC+1-0}{%
\isakeywordONE{thm}\isamarkupfalse%
\ n{\isadigit{2}}pr{\isacharunderscore}{\kern0pt}grk{\isacharunderscore}{\kern0pt}anteC%
\isanewline%
}%
\SNIP{Hybrids-Paper-Statements:thm:n2pr-grk-anteC+1-1}{%
\isa{\isaconst{n{\isadigit{2}}pr}\ \isaconst{grk{\isacharunderscore}{\kern0pt}anteC}}%
}%
\SNIP{Hybrids-Paper-Statements:thm:n2pr-grk-arC+1-0}{%
\isakeywordONE{thm}\isamarkupfalse%
\ n{\isadigit{2}}pr{\isacharunderscore}{\kern0pt}grk{\isacharunderscore}{\kern0pt}arC%
\isanewline%
}%
\SNIP{Hybrids-Paper-Statements:thm:n2pr-grk-arC+1-1}{%
\isa{\isaconst{n{\isadigit{2}}pr}\ \isaconst{grk{\isacharunderscore}{\kern0pt}arC}}%
}%
\SNIP{Hybrids-Paper-Statements:thm:n2pr-ouniv-code+1-0}{%
\isakeywordONE{thm}\isamarkupfalse%
\ n{\isadigit{2}}pr{\isacharunderscore}{\kern0pt}ouniv{\isacharunderscore}{\kern0pt}code%
\isanewline%
}%
\SNIP{Hybrids-Paper-Statements:thm:n2pr-ouniv-code+1-1}{%
\isa{\isaconst{n{\isadigit{2}}pr}\ {\isacharparenleft}{\kern0pt}{\isasymlambda}\isabound{x}\ \isabound{y}{\isachardot}{\kern0pt}\ {\isasymlbrace}\isaconst{ouniv}\ \isabound{x}{\isasymrbrace}{\isacharparenright}{\kern0pt}}%
}%
\SNIP{Hybrids-Paper-Statements:thm:n2pr-rkg-Hd+1-0}{%
\isakeywordONE{thm}\isamarkupfalse%
\ n{\isadigit{2}}pr{\isacharunderscore}{\kern0pt}rkg{\isacharunderscore}{\kern0pt}Hd%
\isanewline%
}%
\SNIP{Hybrids-Paper-Statements:thm:n2pr-rkg-Hd+1-1}{%
\isa{{\isasymlbrakk}\isaconst{n{\isadigit{2}}pr}\ {\isacharparenleft}{\kern0pt}{\isasymlambda}\isabound{x}\ \isabound{y}{\isachardot}{\kern0pt}\ {\isasymlbrace}\isavar{t}\ \isabound{x}\ \isabound{y}{\isasymrbrace}{\isacharparenright}{\kern0pt}{\isacharsemicolon}{\kern0pt}\ \isaconst{n{\isadigit{2}}pr}\ {\isacharparenleft}{\kern0pt}{\isasymlambda}\isabound{x}\ \isabound{y}{\isachardot}{\kern0pt}\ {\isasymlbrace}\isavar{b}\ \isabound{x}\ \isabound{y}{\isasymrbrace}{\isacharparenright}{\kern0pt}{\isasymrbrakk}\ {\isasymLongrightarrow}\ \isaconst{n{\isadigit{2}}pr}\ {\isacharparenleft}{\kern0pt}{\isasymlambda}\isabound{x}\ \isabound{y}{\isachardot}{\kern0pt}\ {\isasymlbrace}\isaconst{rkg{\isacharunderscore}{\kern0pt}Hd}\ {\isacharparenleft}{\kern0pt}\isavar{t}\ \isabound{x}\ \isabound{y}{\isacharparenright}{\kern0pt}\ {\isacharparenleft}{\kern0pt}\isavar{b}\ \isabound{x}\ \isabound{y}{\isacharparenright}{\kern0pt}{\isasymrbrace}{\isacharparenright}{\kern0pt}}%
}%
\SNIP{Hybrids-Paper-Statements:thm:n2pr-rkr-sp+1-0}{%
\isakeywordONE{thm}\isamarkupfalse%
\ n{\isadigit{2}}pr{\isacharunderscore}{\kern0pt}rkr{\isacharunderscore}{\kern0pt}sp%
\isanewline%
}%
\SNIP{Hybrids-Paper-Statements:thm:n2pr-rkr-sp+1-1}{%
\isa{\isaconst{n{\isadigit{2}}pr}\ {\isacharparenleft}{\kern0pt}{\isasymlambda}\isabound{x}\ \isabound{y}{\isachardot}{\kern0pt}\ {\isasymlbrace}\isavar{t}\ \isabound{x}\ \isabound{y}{\isasymrbrace}{\isacharparenright}{\kern0pt}\ {\isasymLongrightarrow}\ \isaconst{n{\isadigit{2}}pr}\ {\isacharparenleft}{\kern0pt}{\isasymlambda}\isabound{x}\ \isabound{y}{\isachardot}{\kern0pt}\ {\isasymlbrace}\isaconst{rkr{\isacharunderscore}{\kern0pt}sp}\ {\isacharparenleft}{\kern0pt}\isavar{t}\ \isabound{x}\ \isabound{y}{\isacharparenright}{\kern0pt}{\isasymrbrace}{\isacharparenright}{\kern0pt}}%
}%
\SNIP{Hybrids-Paper-Statements:thm:n2pr-rku-ante+1-0}{%
\isakeywordONE{thm}\isamarkupfalse%
\ n{\isadigit{2}}pr{\isacharunderscore}{\kern0pt}rku{\isacharunderscore}{\kern0pt}ante%
\isanewline%
}%
\SNIP{Hybrids-Paper-Statements:thm:n2pr-rku-ante+1-1}{%
\isa{{\isasymlbrakk}\isaconst{n{\isadigit{2}}pr}\ \isavar{p}{\isacharsemicolon}{\kern0pt}\ \isaconst{n{\isadigit{2}}pr}\ {\isacharparenleft}{\kern0pt}{\isasymlambda}\isabound{x}\ \isabound{y}{\isachardot}{\kern0pt}\ {\isasymlbrace}\isavar{ts}\ \isabound{x}\ \isabound{y}{\isasymrbrace}{\isacharparenright}{\kern0pt}{\isasymrbrakk}\ {\isasymLongrightarrow}\ \isaconst{n{\isadigit{2}}pr}\ {\isacharparenleft}{\kern0pt}{\isasymlambda}\isabound{x}\ \isabound{y}{\isachardot}{\kern0pt}\ {\isasymlbrace}\isaconst{rku{\isacharunderscore}{\kern0pt}ante}\ {\isacharparenleft}{\kern0pt}\isavar{p}\ \isabound{x}\ \isabound{y}{\isacharparenright}{\kern0pt}\ {\isacharparenleft}{\kern0pt}\isavar{ts}\ \isabound{x}\ \isabound{y}{\isacharparenright}{\kern0pt}{\isasymrbrace}{\isacharparenright}{\kern0pt}}%
}%
\SNIP{Hybrids-Paper-Statements:thm:n2pr-rku-ar+1-0}{%
\isakeywordONE{thm}\isamarkupfalse%
\ n{\isadigit{2}}pr{\isacharunderscore}{\kern0pt}rku{\isacharunderscore}{\kern0pt}ar%
\isanewline%
}%
\SNIP{Hybrids-Paper-Statements:thm:n2pr-rku-ar+1-1}{%
\isa{\isaconst{n{\isadigit{2}}pr}\ \isavar{p}\ {\isasymLongrightarrow}\ \isaconst{n{\isadigit{2}}pr}\ {\isacharparenleft}{\kern0pt}{\isasymlambda}\isabound{x}\ \isabound{y}{\isachardot}{\kern0pt}\ \isaconst{rku{\isacharunderscore}{\kern0pt}ar}\ {\isacharparenleft}{\kern0pt}\isavar{p}\ \isabound{x}\ \isabound{y}{\isacharparenright}{\kern0pt}{\isacharparenright}{\kern0pt}}%
}%
\SNIP{Hybrids-Paper-Statements:thm:n2pr-rku-good+1-0}{%
\isakeywordONE{thm}\isamarkupfalse%
\ n{\isadigit{2}}pr{\isacharunderscore}{\kern0pt}rku{\isacharunderscore}{\kern0pt}good%
\isanewline%
}%
\SNIP{Hybrids-Paper-Statements:thm:n2pr-rku-good+1-1}{%
\isa{\isaconst{n{\isadigit{2}}pr}\ \isavar{p}\ {\isasymLongrightarrow}\ \isaconst{n{\isadigit{2}}pr}\ {\isacharparenleft}{\kern0pt}{\isasymlambda}\isabound{x}\ \isabound{y}{\isachardot}{\kern0pt}\ {\isasymlbrace}\isaconst{rku{\isacharunderscore}{\kern0pt}good}\ {\isacharparenleft}{\kern0pt}\isavar{p}\ \isabound{x}\ \isabound{y}{\isacharparenright}{\kern0pt}{\isasymrbrace}{\isacharparenright}{\kern0pt}}%
}%
\SNIP{Hybrids-Paper-Statements:thm:n2pr-rku-mem+1-0}{%
\isakeywordONE{thm}\isamarkupfalse%
\ n{\isadigit{2}}pr{\isacharunderscore}{\kern0pt}rku{\isacharunderscore}{\kern0pt}mem%
\isanewline%
}%
\SNIP{Hybrids-Paper-Statements:thm:n2pr-rku-mem+1-1}{%
\isa{\isaconst{n{\isadigit{2}}pr}\ \isavar{p}\ {\isasymLongrightarrow}\ \isaconst{n{\isadigit{2}}pr}\ {\isacharparenleft}{\kern0pt}{\isasymlambda}\isabound{x}\ \isabound{y}{\isachardot}{\kern0pt}\ {\isasymlbrace}\isavar{p}\ \isabound{x}\ \isabound{y}\ {\isasymin}\ \isaconst{rku{\isacharunderscore}{\kern0pt}E}{\isasymrbrace}{\isacharparenright}{\kern0pt}}%
}%
\SNIP{Hybrids-Paper-Statements:thm:n2pr-rsxT-code+1-0}{%
\isakeywordONE{thm}\isamarkupfalse%
\ n{\isadigit{2}}pr{\isacharunderscore}{\kern0pt}rsxT{\isacharunderscore}{\kern0pt}code%
\isanewline%
}%
\SNIP{Hybrids-Paper-Statements:thm:n2pr-rsxT-code+1-1}{%
\isa{\isaconst{n{\isadigit{2}}pr}\ {\isacharparenleft}{\kern0pt}{\isasymlambda}\isabound{x}\ \isabound{y}{\isachardot}{\kern0pt}\ {\isasymlbrace}\isaconst{rsxT}\ \isabound{x}{\isasymrbrace}{\isacharparenright}{\kern0pt}}%
}%
\SNIP{Hybrids-Paper-Statements:thm:ofam-app-osr+1-0}{%
\isakeywordONE{thm}\isamarkupfalse%
\ ofam{\isacharunderscore}{\kern0pt}app{\isacharunderscore}{\kern0pt}osr%
\isanewline%
}%
\SNIP{Hybrids-Paper-Statements:thm:ofam-app-osr+1-1}{%
\isa{{\isasymexists}\isabound{s}{\isachardot}{\kern0pt}\ \isaconst{osr}\ \isabound{s}\ {\isacharparenleft}{\kern0pt}\isaconst{ofam}\ \isavar{x}\ \isactrlbold {\isasymcdot}\ {\isacharparenleft}{\kern0pt}\isactrlbold n\isavar{n}{\isacharparenright}{\kern0pt}{\isacharparenright}{\kern0pt}\ {\isasymlbrace}\isaconst{sfApp}\ {\isasymlangle}\isavar{x}{\isacharcomma}{\kern0pt}\isavar{x}{\isasymrangle}\ \isavar{n}\ {\isacharequal}{\kern0pt}\ {\isadigit{0}}{\isasymrbrace}}%
}%
\SNIP{Hybrids-Paper-Statements:thm:ofam-inst-iff+1-0}{%
\isakeywordONE{thm}\isamarkupfalse%
\ ofam{\isacharunderscore}{\kern0pt}inst{\isacharunderscore}{\kern0pt}iff%
\isanewline%
}%
\SNIP{Hybrids-Paper-Statements:thm:ofam-inst-iff+1-1}{%
\isa{{\isacharparenleft}{\kern0pt}{\isasymemptyset}\ {\isasymturnstile}\ \isaconst{ofam}\ \isavar{x}\ \isactrlbold {\isasymcdot}\ {\isacharparenleft}{\kern0pt}\isactrlbold n\isavar{n}{\isacharparenright}{\kern0pt}{\isacharparenright}{\kern0pt}\ {\isacharequal}{\kern0pt}\ {\isacharparenleft}{\kern0pt}\isaconst{sfApp}\ {\isasymlangle}\isavar{x}{\isacharcomma}{\kern0pt}\isavar{x}{\isasymrangle}\ \isavar{n}\ {\isacharequal}{\kern0pt}\ {\isadigit{0}}{\isacharparenright}{\kern0pt}}%
}%
\SNIP{Hybrids-Paper-Statements:thm:osr-notT+1-0}{%
\isakeywordONE{thm}\isamarkupfalse%
\ osr{\isacharunderscore}{\kern0pt}notT%
\isanewline%
}%
\SNIP{Hybrids-Paper-Statements:thm:osr-notT+1-1}{%
\isa{\isaconst{osr}\ \isavar{s}\ \isavar{a}\ {\isasymlbrace}\isaconst{False}{\isasymrbrace}\ {\isasymLongrightarrow}\ \isaconst{osr}\ {\isacharparenleft}{\kern0pt}\isaconst{Suc}\ \isavar{s}{\isacharparenright}{\kern0pt}\ {\isacharparenleft}{\kern0pt}\isactrlbold {\isasymnot}\isavar{a}{\isacharparenright}{\kern0pt}\ {\isasymlbrace}\isaconst{True}{\isasymrbrace}}%
}%
\SNIP{Hybrids-Paper-Statements:thm:osr-orF+1-0}{%
\isakeywordONE{thm}\isamarkupfalse%
\ osr{\isacharunderscore}{\kern0pt}orF%
\isanewline%
}%
\SNIP{Hybrids-Paper-Statements:thm:osr-orF+1-1}{%
\isa{{\isasymlbrakk}\isaconst{osr}\ \isavar{s}\ \isavar{a}\ {\isasymlbrace}\isaconst{False}{\isasymrbrace}{\isacharsemicolon}{\kern0pt}\ \isaconst{osr}\ \isavar{s}\ \isavar{b}\ {\isasymlbrace}\isaconst{False}{\isasymrbrace}{\isasymrbrakk}\ {\isasymLongrightarrow}\ \isaconst{osr}\ {\isacharparenleft}{\kern0pt}\isaconst{Suc}\ \isavar{s}{\isacharparenright}{\kern0pt}\ {\isacharparenleft}{\kern0pt}\isavar{a}\ \isactrlbold {\isasymor}\ \isavar{b}{\isacharparenright}{\kern0pt}\ {\isasymlbrace}\isaconst{False}{\isasymrbrace}}%
}%
\SNIP{Hybrids-Paper-Statements:thm:osr-orT1+1-0}{%
\isakeywordONE{thm}\isamarkupfalse%
\ osr{\isacharunderscore}{\kern0pt}orT{\isadigit{1}}%
\isanewline%
}%
\SNIP{Hybrids-Paper-Statements:thm:osr-orT1+1-1}{%
\isa{\isaconst{osr}\ \isavar{s}\ \isavar{a}\ {\isasymlbrace}\isaconst{True}{\isasymrbrace}\ {\isasymLongrightarrow}\ \isaconst{osr}\ {\isacharparenleft}{\kern0pt}\isaconst{Suc}\ \isavar{s}{\isacharparenright}{\kern0pt}\ {\isacharparenleft}{\kern0pt}\isavar{a}\ \isactrlbold {\isasymor}\ \isavar{b}{\isacharparenright}{\kern0pt}\ {\isasymlbrace}\isaconst{True}{\isasymrbrace}}%
}%
\SNIP{Hybrids-Paper-Statements:thm:osr-orT2+1-0}{%
\isakeywordONE{thm}\isamarkupfalse%
\ osr{\isacharunderscore}{\kern0pt}orT{\isadigit{2}}%
\isanewline%
}%
\SNIP{Hybrids-Paper-Statements:thm:osr-orT2+1-1}{%
\isa{\isaconst{osr}\ \isavar{s}\ \isavar{b}\ {\isasymlbrace}\isaconst{True}{\isasymrbrace}\ {\isasymLongrightarrow}\ \isaconst{osr}\ {\isacharparenleft}{\kern0pt}\isaconst{Suc}\ \isavar{s}{\isacharparenright}{\kern0pt}\ {\isacharparenleft}{\kern0pt}\isavar{a}\ \isactrlbold {\isasymor}\ \isavar{b}{\isacharparenright}{\kern0pt}\ {\isasymlbrace}\isaconst{True}{\isasymrbrace}}%
}%
\SNIP{Hybrids-Paper-Statements:thm:renp-ouniv+1-0}{%
\isakeywordONE{thm}\isamarkupfalse%
\ renp{\isacharunderscore}{\kern0pt}ouniv%
\isanewline%
}%
\SNIP{Hybrids-Paper-Statements:thm:renp-ouniv+1-1}{%
\isa{\isaconst{renp}\ {\isacharparenleft}{\kern0pt}{\isasymlambda}\isabound{x}{\isachardot}{\kern0pt}\ {\isasymemptyset}\ {\isasymturnstile}\ \isaconst{ouniv}\ \isabound{x}{\isacharparenright}{\kern0pt}}%
}%
\SNIP{Hybrids-Paper-Statements:thm:rga-complete-val+1-0}{%
\isakeywordONE{thm}\isamarkupfalse%
\ rga{\isacharunderscore}{\kern0pt}complete{\isacharunderscore}{\kern0pt}val%
\isanewline%
}%
\SNIP{Hybrids-Paper-Statements:thm:rga-complete-val+1-1}{%
\isa{{\isasymlbrakk}\isaconst{osr}\ \isavar{s}\ \isavar{a}\ \isavar{r}{\isacharsemicolon}{\kern0pt}\ \isaconst{wft}\ \isavar{a}{\isasymrbrakk}\ {\isasymLongrightarrow}\ {\isasymemptyset}\ {\isasymturnstile}\ \isavar{a}\ \isactrlbold {\isacharequal}{\kern0pt}\ \isactrlbold n\isavar{r}}%
}%
\SNIP{Hybrids-Paper-Statements:thm:rk0-EI+1-0}{%
\isakeywordONE{thm}\isamarkupfalse%
\ rk{\isadigit{0}}{\isacharunderscore}{\kern0pt}EI%
\isanewline%
}%
\SNIP{Hybrids-Paper-Statements:thm:rk0-EI+1-1}{%
\isa{{\isasymlbrakk}\isavar{k}\ {\isasymin}\ \isavar{E}{\isacharsemicolon}{\kern0pt}\ \isaconst{length}\ \isavar{ts}\ {\isacharequal}{\kern0pt}\ \isavar{ar}\ \isavar{k}{\isacharsemicolon}{\kern0pt}\ \isaconst{wftx}\ \isavar{E}\ {\isacharparenleft}{\kern0pt}\isaconst{sri{\isacharunderscore}{\kern0pt}tab{\isachardot}{\kern0pt}sri{\isacharunderscore}{\kern0pt}F}\ \isavar{k}\ \isavar{ts}\ \isavar{b}{\isacharparenright}{\kern0pt}{\isacharsemicolon}{\kern0pt}\ \isavar{P}\ {\isasymC}{\isasymlbrakk}\isavar{{\isasymGamma}}\ {\isasymturnstile}\ \isaconst{sri{\isacharunderscore}{\kern0pt}tab{\isachardot}{\kern0pt}sri{\isacharunderscore}{\kern0pt}F}\ \isavar{k}\ \isavar{ts}\ \isavar{b}{\isasymrbrakk}{\isacharsemicolon}{\kern0pt}\ \isavar{P}\ {\isasymC}{\isasymlbrakk}\isavar{{\isasymGamma}}\ {\isasymturnstile}\ \isavar{ante}\ \isavar{k}\ \isavar{ts}{\isasymrbrakk}{\isasymrbrakk}\ {\isasymLongrightarrow}\ \isaconst{sri{\isacharunderscore}{\kern0pt}tab{\isachardot}{\kern0pt}sri{\isacharunderscore}{\kern0pt}E}\ \isavar{E}\ \isavar{ar}\ \isavar{ante}\ \isavar{P}\ \isavar{{\isasymGamma}}\ \isavar{b}}%
}%
\SNIP{Hybrids-Paper-Statements:thm:rk0-II+1-0}{%
\isakeywordONE{thm}\isamarkupfalse%
\ rk{\isadigit{0}}{\isacharunderscore}{\kern0pt}II%
\isanewline%
}%
\SNIP{Hybrids-Paper-Statements:thm:rk0-II+1-1}{%
\isa{{\isasymlbrakk}\isavar{k}\ {\isasymin}\ \isavar{E}{\isacharsemicolon}{\kern0pt}\ \isaconst{length}\ \isavar{ts}\ {\isacharequal}{\kern0pt}\ \isavar{ar}\ \isavar{k}{\isacharsemicolon}{\kern0pt}\ \isaconst{wftx}\ \isavar{E}\ {\isacharparenleft}{\kern0pt}\isaconst{sri{\isacharunderscore}{\kern0pt}tab{\isachardot}{\kern0pt}sri{\isacharunderscore}{\kern0pt}F}\ \isavar{k}\ \isavar{ts}\ \isavar{b}{\isacharparenright}{\kern0pt}{\isacharsemicolon}{\kern0pt}\ {\isasymforall}\isabound{t}{\isasymin}\isaconst{set}\ \isavar{ts}{\isachardot}{\kern0pt}\ \isavar{P}\ {\isasymC}{\isasymlbrakk}\isavar{{\isasymGamma}}\ {\isasymturnstile}\ \isabound{t}\ \isactrlbold N{\isasymrbrakk}{\isacharsemicolon}{\kern0pt}\ \isavar{P}\ {\isasymC}{\isasymlbrakk}\isavar{ante}\ \isavar{k}\ \isavar{ts}\ {\isasymtriangleright}\ \isavar{{\isasymGamma}}\ {\isasymturnstile}\ \isavar{b}{\isasymrbrakk}{\isasymrbrakk}\ {\isasymLongrightarrow}\ \isaconst{sri{\isacharunderscore}{\kern0pt}tab{\isachardot}{\kern0pt}sri{\isacharunderscore}{\kern0pt}I}\ \isavar{E}\ \isavar{ar}\ \isavar{ante}\ \isavar{P}\ \isavar{{\isasymGamma}}\ {\isacharparenleft}{\kern0pt}\isaconst{sri{\isacharunderscore}{\kern0pt}tab{\isachardot}{\kern0pt}sri{\isacharunderscore}{\kern0pt}F}\ \isavar{k}\ \isavar{ts}\ \isavar{b}{\isacharparenright}{\kern0pt}}%
}%
\SNIP{Hybrids-Paper-Statements:thm:rk0-derives+1-0}{%
\isakeywordONE{thm}\isamarkupfalse%
\ rk{\isadigit{0}}{\isacharunderscore}{\kern0pt}derives%
\isanewline%
}%
\SNIP{Hybrids-Paper-Statements:thm:rk0-derives+1-1}{%
\isa{\isaconst{sri{\isacharunderscore}{\kern0pt}host{\isachardot}{\kern0pt}sri{\isacharunderscore}{\kern0pt}derives}\ \isavar{E}\ \isavar{ar}\ \isavar{ante}\ \isavar{X}\ {\isacharparenleft}{\kern0pt}{\isasymlambda}{\isacharunderscore}{\kern0pt}\ {\isacharunderscore}{\kern0pt}{\isachardot}{\kern0pt}\ {\isacharbrackleft}{\kern0pt}{\isacharbrackright}{\kern0pt}{\isacharparenright}{\kern0pt}\ \isavar{P}\ \isavar{{\isasymGamma}}\ \isavar{c}\ {\isacharequal}{\kern0pt}\ {\isacharparenleft}{\kern0pt}\isavar{P}\ {\isasymD}{\isasymlbrakk}\isavar{{\isasymGamma}}\ {\isasymturnstile}\ \isavar{c}{\isasymrbrakk}\ {\isasymor}\ \isaconst{sri{\isacharunderscore}{\kern0pt}tab{\isachardot}{\kern0pt}sri{\isacharunderscore}{\kern0pt}wrows}\ \isavar{E}\ \isavar{P}\ \isavar{{\isasymGamma}}\ \isavar{c}\ {\isasymor}\ \isaconst{sri{\isacharunderscore}{\kern0pt}tab{\isachardot}{\kern0pt}sri{\isacharunderscore}{\kern0pt}nind}\ \isavar{E}\ \isavar{P}\ \isavar{{\isasymGamma}}\ \isavar{c}\ {\isasymor}\ \isaconst{sri{\isacharunderscore}{\kern0pt}tab{\isachardot}{\kern0pt}sri{\isacharunderscore}{\kern0pt}I}\ \isavar{E}\ \isavar{ar}\ \isavar{ante}\ \isavar{P}\ \isavar{{\isasymGamma}}\ \isavar{c}\ {\isasymor}\ \isaconst{sri{\isacharunderscore}{\kern0pt}tab{\isachardot}{\kern0pt}sri{\isacharunderscore}{\kern0pt}E}\ \isavar{E}\ \isavar{ar}\ \isavar{ante}\ \isavar{P}\ \isavar{{\isasymGamma}}\ \isavar{c}\ {\isasymor}\ \isavar{X}\ \isavar{P}\ \isavar{{\isasymGamma}}\ \isavar{c}{\isacharparenright}{\kern0pt}}%
}%
\SNIP{Hybrids-Paper-Statements:thm:rkg-HT-eT+1-0}{%
\isakeywordONE{thm}\isamarkupfalse%
\ rkg{\isacharunderscore}{\kern0pt}HT{\isacharunderscore}{\kern0pt}eT%
\isanewline%
}%
\SNIP{Hybrids-Paper-Statements:thm:rkg-HT-eT+1-1}{%
\isa{\isaconst{rkg{\isacharunderscore}{\kern0pt}HT}\ {\isacharparenleft}{\kern0pt}\isaconst{rkg{\isacharunderscore}{\kern0pt}eT}\ \isavar{D}{\isacharparenright}{\kern0pt}\ {\isacharequal}{\kern0pt}\ \isaconst{rktHT}\ \isaconst{grk{\isacharunderscore}{\kern0pt}imp}\ \isavar{D}}%
}%
\SNIP{Hybrids-Paper-Statements:thm:rkg-Hd-eT+1-0}{%
\isakeywordONE{thm}\isamarkupfalse%
\ rkg{\isacharunderscore}{\kern0pt}Hd{\isacharunderscore}{\kern0pt}eT%
\isanewline%
}%
\SNIP{Hybrids-Paper-Statements:thm:rkg-Hd-eT+1-1}{%
\isa{\isaconst{rkg{\isacharunderscore}{\kern0pt}Hd}\ {\isacharparenleft}{\kern0pt}\isaconst{rkg{\isacharunderscore}{\kern0pt}eT}\ \isavar{A}{\isacharparenright}{\kern0pt}\ \isavar{b}\ {\isacharequal}{\kern0pt}\ \isaconst{grk{\isacharunderscore}{\kern0pt}imp}\ {\isacharparenleft}{\kern0pt}\isaconst{rim{\isacharunderscore}{\kern0pt}Dc}\ \isavar{A}{\isacharparenright}{\kern0pt}\ {\isacharparenleft}{\kern0pt}\isaconst{trmVar}\ {\isadigit{2}}{\isacharparenright}{\kern0pt}\ {\isacharparenleft}{\kern0pt}\isaconst{trmVar}\ {\isadigit{1}}{\isacharparenright}{\kern0pt}\ \isactrlbold v\isactrlsub {\isadigit{0}}\ {\isacharparenleft}{\kern0pt}\isaconst{map}\ \isaconst{rktV{\isadigit{5}}}\ {\isacharparenleft}{\kern0pt}\isaconst{rim{\isacharunderscore}{\kern0pt}U}\ \isavar{A}{\isacharparenright}{\kern0pt}{\isacharparenright}{\kern0pt}\ \isavar{b}}%
}%
\SNIP{Hybrids-Paper-Statements:thm:rkg-MT-eT+1-0}{%
\isakeywordONE{thm}\isamarkupfalse%
\ rkg{\isacharunderscore}{\kern0pt}MT{\isacharunderscore}{\kern0pt}eT%
\isanewline%
}%
\SNIP{Hybrids-Paper-Statements:thm:rkg-MT-eT+1-1}{%
\isa{\isaconst{rkg{\isacharunderscore}{\kern0pt}MT}\ {\isacharparenleft}{\kern0pt}\isaconst{rkg{\isacharunderscore}{\kern0pt}eT}\ \isavar{D}{\isacharparenright}{\kern0pt}\ {\isacharequal}{\kern0pt}\ \isaconst{rktMT}\ \isavar{D}}%
}%
\SNIP{Hybrids-Paper-Statements:thm:rkg-RT-eT+1-0}{%
\isakeywordONE{thm}\isamarkupfalse%
\ rkg{\isacharunderscore}{\kern0pt}RT{\isacharunderscore}{\kern0pt}eT%
\isanewline%
}%
\SNIP{Hybrids-Paper-Statements:thm:rkg-RT-eT+1-1}{%
\isa{\isaconst{rkg{\isacharunderscore}{\kern0pt}RT}\ {\isacharparenleft}{\kern0pt}\isaconst{rkg{\isacharunderscore}{\kern0pt}eT}\ \isavar{D}{\isacharparenright}{\kern0pt}\ {\isacharequal}{\kern0pt}\ \isaconst{rktT}\ \isaconst{grk{\isacharunderscore}{\kern0pt}imp}\ \isavar{D}}%
}%
\SNIP{Hybrids-Paper-Statements:thm:rkg-TT-eO+1-0}{%
\isakeywordONE{thm}\isamarkupfalse%
\ rkg{\isacharunderscore}{\kern0pt}TT{\isacharunderscore}{\kern0pt}eO%
\isanewline%
}%
\SNIP{Hybrids-Paper-Statements:thm:rkg-TT-eO+1-1}{%
\isa{\isaconst{rkg{\isacharunderscore}{\kern0pt}TT}\ {\isacharparenleft}{\kern0pt}\isaconst{rkg{\isacharunderscore}{\kern0pt}eO}\ \isavar{t}{\isacharparenright}{\kern0pt}\ {\isacharequal}{\kern0pt}\ \isaconst{rkt{\isacharunderscore}{\kern0pt}TT}\ \isavar{t}}%
}%
\SNIP{Hybrids-Paper-Statements:thm:rkg-gT-eO+1-0}{%
\isakeywordONE{thm}\isamarkupfalse%
\ rkg{\isacharunderscore}{\kern0pt}gT{\isacharunderscore}{\kern0pt}eO%
\isanewline%
}%
\SNIP{Hybrids-Paper-Statements:thm:rkg-gT-eO+1-1}{%
\isa{\isaconst{rkg{\isacharunderscore}{\kern0pt}gT}\ {\isacharparenleft}{\kern0pt}\isaconst{rkg{\isacharunderscore}{\kern0pt}eO}\ \isavar{t}{\isacharparenright}{\kern0pt}\ {\isacharequal}{\kern0pt}\ \isaconst{rkt{\isacharunderscore}{\kern0pt}gT}\ \isavar{t}}%
}%
\SNIP{Hybrids-Paper-Statements:thm:rkr-n2pr-hstepx+1-0}{%
\isakeywordONE{thm}\isamarkupfalse%
\ rkr{\isacharunderscore}{\kern0pt}n{\isadigit{2}}pr{\isacharunderscore}{\kern0pt}hstepx%
\isanewline%
}%
\SNIP{Hybrids-Paper-Statements:thm:rkr-n2pr-hstepx+1-1}{%
\isa{{\isasymlbrakk}{\isasymAnd}\isabound{p}{\isachardot}{\kern0pt}\ \isaconst{n{\isadigit{2}}pr}\ \isabound{p}\ {\isasymLongrightarrow}\ \isaconst{n{\isadigit{2}}pr}\ {\isacharparenleft}{\kern0pt}{\isasymlambda}\isabound{x}\ \isabound{y}{\isachardot}{\kern0pt}\ {\isasymlbrace}\isabound{p}\ \isabound{x}\ \isabound{y}\ {\isasymin}\ \isavar{E}{\isasymrbrace}{\isacharparenright}{\kern0pt}{\isacharsemicolon}{\kern0pt}\ \isaconst{n{\isadigit{2}}pr}\ {\isacharparenleft}{\kern0pt}{\isasymlambda}\isabound{x}\ \isabound{y}{\isachardot}{\kern0pt}\ {\isasymlbrace}\isavar{c}\ \isabound{x}\ \isabound{y}{\isasymrbrace}{\isacharparenright}{\kern0pt}{\isacharsemicolon}{\kern0pt}\ \isaconst{n{\isadigit{2}}pr}\ {\isacharparenleft}{\kern0pt}{\isasymlambda}\isabound{x}\ \isabound{y}{\isachardot}{\kern0pt}\ {\isasymlbrace}\isavar{c{\isacharprime}{\kern0pt}}\ \isabound{x}\ \isabound{y}{\isasymrbrace}{\isacharparenright}{\kern0pt}{\isasymrbrakk}\ {\isasymLongrightarrow}\ \isaconst{n{\isadigit{2}}pr}\ {\isacharparenleft}{\kern0pt}{\isasymlambda}\isabound{x}\ \isabound{y}{\isachardot}{\kern0pt}\ {\isasymlbrace}\isaconst{hstepx}\ \isavar{E}\ {\isacharparenleft}{\kern0pt}\isavar{c}\ \isabound{x}\ \isabound{y}{\isacharparenright}{\kern0pt}\ {\isacharparenleft}{\kern0pt}\isavar{c{\isacharprime}{\kern0pt}}\ \isabound{x}\ \isabound{y}{\isacharparenright}{\kern0pt}{\isasymrbrace}{\isacharparenright}{\kern0pt}}%
}%
\SNIP{Hybrids-Paper-Statements:thm:rkr-ofam-inst-refute+1-0}{%
\isakeywordONE{thm}\isamarkupfalse%
\ rkr{\isacharunderscore}{\kern0pt}ofam{\isacharunderscore}{\kern0pt}inst{\isacharunderscore}{\kern0pt}refute%
\isanewline%
}%
\SNIP{Hybrids-Paper-Statements:thm:rkr-ofam-inst-refute+1-1}{%
\isa{\isaconst{sfApp}\ {\isasymlangle}\isavar{x}{\isacharcomma}{\kern0pt}\isavar{x}{\isasymrangle}\ \isavar{n}\ {\isasymnoteq}\ {\isadigit{0}}\ {\isasymLongrightarrow}\ {\isasymemptyset}\ {\isasymturnstile}\ \isactrlbold {\isasymnot}\isaconst{ofam}\ \isavar{x}\ \isactrlbold {\isasymcdot}\ {\isacharparenleft}{\kern0pt}\isactrlbold n\isavar{n}{\isacharparenright}{\kern0pt}}%
}%
\SNIP{Hybrids-Paper-Statements:thm:rkt-ccode-cc+1-0}{%
\isakeywordONE{thm}\isamarkupfalse%
\ rkt{\isacharunderscore}{\kern0pt}ccode{\isacharunderscore}{\kern0pt}cc%
\isanewline%
}%
\SNIP{Hybrids-Paper-Statements:thm:rkt-ccode-cc+1-1}{%
\isa{\isaconst{ccode}\ {\isacharparenleft}{\kern0pt}\isaconst{gmk{\isacharunderscore}{\kern0pt}cc}\ \isavar{f}\ \isavar{t}{\isacharparenright}{\kern0pt}\ {\isacharequal}{\kern0pt}\ \isaconst{rkt{\isacharunderscore}{\kern0pt}sf}\ \isavar{f}\ {\isasymdownharpoonleft}\ \isaconst{rkt{\isacharunderscore}{\kern0pt}TT}\ \isavar{t}}%
}%
\SNIP{Hybrids-Paper-Statements:thm:rkt-gmkC-tmpl+1-0}{%
\isakeywordONE{thm}\isamarkupfalse%
\ rkt{\isacharunderscore}{\kern0pt}gmkC{\isacharunderscore}{\kern0pt}tmpl%
\isanewline%
}%
\SNIP{Hybrids-Paper-Statements:thm:rkt-gmkC-tmpl+1-1}{%
\isa{\isaconst{gmkC}\ \isavar{t}\ \isavar{{\isasymrho}}\ {\isacharequal}{\kern0pt}\ \isaconst{cmLk}\ \isavar{{\isasymrho}}\ {\isasymdownharpoonleft}\ \isaconst{rkt{\isacharunderscore}{\kern0pt}gT}\ \isavar{t}}%
}%
\SNIP{Hybrids-Paper-Statements:thm:rkt-hyp-tmpl+1-0}{%
\isakeywordONE{thm}\isamarkupfalse%
\ rkt{\isacharunderscore}{\kern0pt}hyp{\isacharunderscore}{\kern0pt}tmpl%
\isanewline%
}%
\SNIP{Hybrids-Paper-Statements:thm:rkt-hyp-tmpl+1-1}{%
\isa{\isaconst{rim{\isacharunderscore}{\kern0pt}impS}\ \isavar{imp}\ {\isasymLongrightarrow}\ \isaconst{rim{\isacharunderscore}{\kern0pt}hyp}\ \isavar{imp}\ \isavar{D}\ \isaconst{gmsV}\ \isavar{{\isasymrho}}\ \isavar{x}\ \isavar{x{\isacharprime}{\kern0pt}}\ \isavar{w}\ {\isacharequal}{\kern0pt}\ \isaconst{rktM}\ \isavar{x}\ \isavar{x{\isacharprime}{\kern0pt}}\ \isavar{w}\ \isavar{{\isasymrho}}\ {\isasymdownharpoonleft}\ \isaconst{rktHT}\ \isavar{imp}\ \isavar{D}}%
}%
\SNIP{Hybrids-Paper-Statements:thm:rkt-mat-tmpl+1-0}{%
\isakeywordONE{thm}\isamarkupfalse%
\ rkt{\isacharunderscore}{\kern0pt}mat{\isacharunderscore}{\kern0pt}tmpl%
\isanewline%
}%
\SNIP{Hybrids-Paper-Statements:thm:rkt-mat-tmpl+1-1}{%
\isa{\isaconst{gmk{\isacharunderscore}{\kern0pt}mat}\ \isavar{D}\ \isaconst{gmsV}\ \isavar{{\isasymrho}}\ \isavar{x}\ \isavar{x{\isacharprime}{\kern0pt}}\ \isavar{w}\ {\isacharequal}{\kern0pt}\ \isaconst{rktM}\ \isavar{x}\ \isavar{x{\isacharprime}{\kern0pt}}\ \isavar{w}\ \isavar{{\isasymrho}}\ {\isasymdownharpoonleft}\ \isaconst{rktMT}\ \isavar{D}}%
}%
\SNIP{Hybrids-Paper-Statements:thm:rkt-per-tmpl+1-0}{%
\isakeywordONE{thm}\isamarkupfalse%
\ rkt{\isacharunderscore}{\kern0pt}per{\isacharunderscore}{\kern0pt}tmpl%
\isanewline%
}%
\SNIP{Hybrids-Paper-Statements:thm:rkt-per-tmpl+1-1}{%
\isa{\isaconst{rim{\isacharunderscore}{\kern0pt}impS}\ \isavar{imp}\ {\isasymLongrightarrow}\ \isaconst{rim{\isacharunderscore}{\kern0pt}per}\ \isavar{imp}\ \isavar{D}\ \isaconst{gmsV}\ \isavar{{\isasymrho}}\ \isavar{z}\ \isavar{z{\isacharprime}{\kern0pt}}\ {\isacharequal}{\kern0pt}\ \isaconst{rktP}\ \isavar{z}\ \isavar{z{\isacharprime}{\kern0pt}}\ \isavar{{\isasymrho}}\ {\isasymdownharpoonleft}\ \isaconst{rktT}\ \isavar{imp}\ \isavar{D}}%
}%
\SNIP{Hybrids-Paper-Statements:thm:rku-ante-good+1-0}{%
\isakeywordONE{thm}\isamarkupfalse%
\ rku{\isacharunderscore}{\kern0pt}ante{\isacharunderscore}{\kern0pt}good%
\isanewline%
}%
\SNIP{Hybrids-Paper-Statements:thm:rku-ante-good+1-1}{%
\isa{{\isasymlbrakk}\isaconst{rku{\isacharunderscore}{\kern0pt}good}\ \isavar{k}{\isacharsemicolon}{\kern0pt}\ \isaconst{length}\ \isavar{ts}\ {\isacharequal}{\kern0pt}\ \isaconst{rku{\isacharunderscore}{\kern0pt}ar}\ \isavar{k}{\isasymrbrakk}\ {\isasymLongrightarrow}\ \isaconst{rku{\isacharunderscore}{\kern0pt}ante}\ \isavar{k}\ \isavar{ts}\ {\isacharequal}{\kern0pt}\ \isaconst{trm{\isacharunderscore}{\kern0pt}subf}\ {\isacharparenleft}{\kern0pt}\isaconst{rku{\isacharunderscore}{\kern0pt}slf}\ \isavar{ts}{\isacharparenright}{\kern0pt}\ {\isacharparenleft}{\kern0pt}\isaconst{rku{\isacharunderscore}{\kern0pt}T}\ \isavar{k}{\isacharparenright}{\kern0pt}}%
}%
\SNIP{Hybrids-Paper-Statements:thm:rku-entails-re+1-0}{%
\isakeywordONE{thm}\isamarkupfalse%
\ rku{\isacharunderscore}{\kern0pt}entails{\isacharunderscore}{\kern0pt}re%
\isanewline%
}%
\SNIP{Hybrids-Paper-Statements:thm:rku-entails-re+1-1}{%
\isa{\isaconst{renp}\ {\isacharparenleft}{\kern0pt}{\isasymlambda}\isabound{z}{\isachardot}{\kern0pt}\ \isaconst{prf{\isacharunderscore}{\kern0pt}derives{\isachardot}{\kern0pt}entails}\ {\isacharparenleft}{\kern0pt}\isaconst{sri{\isacharunderscore}{\kern0pt}host{\isachardot}{\kern0pt}sri{\isacharunderscore}{\kern0pt}derives}\ \isaconst{rku{\isacharunderscore}{\kern0pt}E}\ \isaconst{rku{\isacharunderscore}{\kern0pt}ar}\ \isaconst{rku{\isacharunderscore}{\kern0pt}ante}\ \isaconst{sri{\isacharunderscore}{\kern0pt}noX}\ {\isacharparenleft}{\kern0pt}{\isasymlambda}{\isacharunderscore}{\kern0pt}\ {\isacharunderscore}{\kern0pt}{\isachardot}{\kern0pt}\ {\isacharbrackleft}{\kern0pt}{\isacharbrackright}{\kern0pt}{\isacharparenright}{\kern0pt}{\isacharparenright}{\kern0pt}\ {\isacharparenleft}{\kern0pt}\isaconst{decode}\ {\isacharparenleft}{\kern0pt}\isaconst{cpx}\ \isabound{z}{\isacharparenright}{\kern0pt}{\isacharparenright}{\kern0pt}\ {\isacharparenleft}{\kern0pt}\isaconst{decode}\ {\isacharparenleft}{\kern0pt}\isaconst{cpy}\ \isabound{z}{\isacharparenright}{\kern0pt}{\isacharparenright}{\kern0pt}{\isacharparenright}{\kern0pt}}%
}%
\SNIP{Hybrids-Paper-Statements:thm:rku-halting-undecided+1-0}{%
\isakeywordONE{thm}\isamarkupfalse%
\ rku{\isacharunderscore}{\kern0pt}halting{\isacharunderscore}{\kern0pt}undecided%
\isanewline%
}%
\SNIP{Hybrids-Paper-Statements:thm:rku-halting-undecided+1-1}{%
\isa{{\isasymexists}\isabound{x}{\isachardot}{\kern0pt}\ \isabound{x}\ {\isasymin}\ {\isacharminus}{\kern0pt}\ \isaconst{diagK}\ {\isasymand}\ {\isasymnot}\ \isaconst{prf{\isacharunderscore}{\kern0pt}derives{\isachardot}{\kern0pt}entails}\ {\isacharparenleft}{\kern0pt}\isaconst{sri{\isacharunderscore}{\kern0pt}host{\isachardot}{\kern0pt}sri{\isacharunderscore}{\kern0pt}derives}\ \isaconst{rku{\isacharunderscore}{\kern0pt}E}\ \isaconst{rku{\isacharunderscore}{\kern0pt}ar}\ \isaconst{rku{\isacharunderscore}{\kern0pt}ante}\ \isaconst{sri{\isacharunderscore}{\kern0pt}noX}\ {\isacharparenleft}{\kern0pt}{\isasymlambda}{\isacharunderscore}{\kern0pt}\ {\isacharunderscore}{\kern0pt}{\isachardot}{\kern0pt}\ {\isacharbrackleft}{\kern0pt}{\isacharbrackright}{\kern0pt}{\isacharparenright}{\kern0pt}{\isacharparenright}{\kern0pt}\ {\isasymemptyset}\ {\isacharparenleft}{\kern0pt}\isactrlbold A\ \isactrlbold {\isasymcdot}\ \isaconst{ofam}\ \isabound{x}{\isacharparenright}{\kern0pt}\ {\isasymand}\ {\isasymnot}\ \isaconst{prf{\isacharunderscore}{\kern0pt}derives{\isachardot}{\kern0pt}entails}\ {\isacharparenleft}{\kern0pt}\isaconst{sri{\isacharunderscore}{\kern0pt}host{\isachardot}{\kern0pt}sri{\isacharunderscore}{\kern0pt}derives}\ \isaconst{rku{\isacharunderscore}{\kern0pt}E}\ \isaconst{rku{\isacharunderscore}{\kern0pt}ar}\ \isaconst{rku{\isacharunderscore}{\kern0pt}ante}\ \isaconst{sri{\isacharunderscore}{\kern0pt}noX}\ {\isacharparenleft}{\kern0pt}{\isasymlambda}{\isacharunderscore}{\kern0pt}\ {\isacharunderscore}{\kern0pt}{\isachardot}{\kern0pt}\ {\isacharbrackleft}{\kern0pt}{\isacharbrackright}{\kern0pt}{\isacharparenright}{\kern0pt}{\isacharparenright}{\kern0pt}\ {\isasymemptyset}\ {\isacharparenleft}{\kern0pt}\isactrlbold {\isasymnot}\isactrlbold A\ \isactrlbold {\isasymcdot}\ \isaconst{ofam}\ \isabound{x}{\isacharparenright}{\kern0pt}}%
}%
\SNIP{Hybrids-Paper-Statements:thm:rku-no-biv+1-0}{%
\isakeywordONE{thm}\isamarkupfalse%
\ rku{\isacharunderscore}{\kern0pt}no{\isacharunderscore}{\kern0pt}biv%
\isanewline%
}%
\SNIP{Hybrids-Paper-Statements:thm:rku-no-biv+1-1}{%
\isa{{\isasymexists}\isabound{x}{\isachardot}{\kern0pt}\ \isabound{x}\ {\isasymin}\ {\isacharminus}{\kern0pt}\ \isaconst{diagK}\ {\isasymand}\ {\isasymnot}\ \isaconst{prf{\isacharunderscore}{\kern0pt}derives{\isachardot}{\kern0pt}entails}\ {\isacharparenleft}{\kern0pt}\isaconst{sri{\isacharunderscore}{\kern0pt}host{\isachardot}{\kern0pt}sri{\isacharunderscore}{\kern0pt}derives}\ \isaconst{rku{\isacharunderscore}{\kern0pt}E}\ \isaconst{rku{\isacharunderscore}{\kern0pt}ar}\ \isaconst{rku{\isacharunderscore}{\kern0pt}ante}\ \isaconst{sri{\isacharunderscore}{\kern0pt}noX}\ {\isacharparenleft}{\kern0pt}{\isasymlambda}{\isacharunderscore}{\kern0pt}\ {\isacharunderscore}{\kern0pt}{\isachardot}{\kern0pt}\ {\isacharbrackleft}{\kern0pt}{\isacharbrackright}{\kern0pt}{\isacharparenright}{\kern0pt}{\isacharparenright}{\kern0pt}\ {\isasymemptyset}\ {\isacharparenleft}{\kern0pt}\isactrlbold A\ \isactrlbold {\isasymcdot}\ \isaconst{ofam}\ \isabound{x}\ \isactrlbold B{\isacharparenright}{\kern0pt}}%
}%
\SNIP{Hybrids-Paper-Statements:thm:rku-ok-bad+1-0}{%
\isakeywordONE{thm}\isamarkupfalse%
\ rku{\isacharunderscore}{\kern0pt}ok{\isacharunderscore}{\kern0pt}bad%
\isanewline%
}%
\SNIP{Hybrids-Paper-Statements:thm:rku-ok-bad+1-1}{%
\isa{\isaconst{sri{\isacharunderscore}{\kern0pt}ok}\ {\isacharbraceleft}{\kern0pt}\isabound{k}{\isachardot}{\kern0pt}\ {\isadigit{1}}{\isadigit{0}}{\isadigit{0}}{\isadigit{0}}\ {\isasymle}\ \isabound{k}{\isacharbraceright}{\kern0pt}\ \isavar{P}\ {\isacharparenleft}{\kern0pt}\isactrlbold {\isadigit{0}}\ \isactrlbold {\isacharequal}{\kern0pt}\ \isactrlbold S\ \isactrlbold {\isadigit{0}}{\isacharparenright}{\kern0pt}}%
}%
\SNIP{Hybrids-Paper-Statements:thm:rku-ok-subf+1-0}{%
\isakeywordONE{thm}\isamarkupfalse%
\ rku{\isacharunderscore}{\kern0pt}ok{\isacharunderscore}{\kern0pt}subf%
\isanewline%
}%
\SNIP{Hybrids-Paper-Statements:thm:rku-ok-subf+1-1}{%
\isa{{\isasymlbrakk}\isaconst{sri{\isacharunderscore}{\kern0pt}ok}\ \isavar{E}\ \isavar{P}\ \isavar{t}{\isacharsemicolon}{\kern0pt}\ {\isasymAnd}\isabound{v}{\isachardot}{\kern0pt}\ \isaconst{sri{\isacharunderscore}{\kern0pt}ok}\ \isavar{E}\ \isavar{P}\ {\isacharparenleft}{\kern0pt}\isavar{f}\ \isabound{v}{\isacharparenright}{\kern0pt}{\isasymrbrakk}\ {\isasymLongrightarrow}\ \isaconst{sri{\isacharunderscore}{\kern0pt}ok}\ \isavar{E}\ \isavar{P}\ {\isacharparenleft}{\kern0pt}\isaconst{trm{\isacharunderscore}{\kern0pt}subf}\ \isavar{f}\ \isavar{t}{\isacharparenright}{\kern0pt}}%
}%
\SNIP{Hybrids-Paper-Statements:thm:rku-read-commute+1-0}{%
\isakeywordONE{thm}\isamarkupfalse%
\ rku{\isacharunderscore}{\kern0pt}read{\isacharunderscore}{\kern0pt}commute%
\isanewline%
}%
\SNIP{Hybrids-Paper-Statements:thm:rku-read-commute+1-1}{%
\isa{\isaconst{rku{\isacharunderscore}{\kern0pt}ren}\ \isaconst{rku{\isacharunderscore}{\kern0pt}rdk}\ {\isacharparenleft}{\kern0pt}\isaconst{rim{\isacharunderscore}{\kern0pt}hyp}\ \isaconst{grk{\isacharunderscore}{\kern0pt}imp}\ \isavar{D}\ \isaconst{gmsV}\ \isavar{es}\ \isavar{x}\ \isavar{x{\isacharprime}{\kern0pt}}\ \isavar{w}{\isacharparenright}{\kern0pt}\ {\isacharequal}{\kern0pt}\ \isaconst{rim{\isacharunderscore}{\kern0pt}hyp}\ \isaconst{rku{\isacharunderscore}{\kern0pt}impU}\ \isavar{D}\ \isaconst{gmsV}\ {\isacharparenleft}{\kern0pt}\isaconst{map}\ {\isacharparenleft}{\kern0pt}\isaconst{rku{\isacharunderscore}{\kern0pt}ren}\ \isaconst{rku{\isacharunderscore}{\kern0pt}rdk}{\isacharparenright}{\kern0pt}\ \isavar{es}{\isacharparenright}{\kern0pt}\ {\isacharparenleft}{\kern0pt}\isaconst{rku{\isacharunderscore}{\kern0pt}ren}\ \isaconst{rku{\isacharunderscore}{\kern0pt}rdk}\ \isavar{x}{\isacharparenright}{\kern0pt}\ {\isacharparenleft}{\kern0pt}\isaconst{rku{\isacharunderscore}{\kern0pt}ren}\ \isaconst{rku{\isacharunderscore}{\kern0pt}rdk}\ \isavar{x{\isacharprime}{\kern0pt}}{\isacharparenright}{\kern0pt}\ {\isacharparenleft}{\kern0pt}\isaconst{rku{\isacharunderscore}{\kern0pt}ren}\ \isaconst{rku{\isacharunderscore}{\kern0pt}rdk}\ \isavar{w}{\isacharparenright}{\kern0pt}}%
}%
\SNIP{Hybrids-Paper-Statements:thm:rku-wft-ofamA+1-0}{%
\isakeywordONE{thm}\isamarkupfalse%
\ rku{\isacharunderscore}{\kern0pt}wft{\isacharunderscore}{\kern0pt}ofamA%
\isanewline%
}%
\SNIP{Hybrids-Paper-Statements:thm:rku-wft-ofamA+1-1}{%
\isa{\isaconst{wft}\ {\isacharparenleft}{\kern0pt}\isactrlbold A\ \isactrlbold {\isasymcdot}\ \isaconst{ofam}\ \isavar{x}{\isacharparenright}{\kern0pt}\isasep\isanewline%
}%
\SNIP{Hybrids-Paper-Statements:thm:rku-wft-ofamA+1-2}{%
\isaconst{wft}\ {\isacharparenleft}{\kern0pt}\isactrlbold A\ \isactrlbold {\isasymcdot}\ \isaconst{ofam}\ \isavar{x}\ \isactrlbold B{\isacharparenright}{\kern0pt}\isasep\isanewline%
}%
\SNIP{Hybrids-Paper-Statements:thm:rku-wft-ofamA+1-3}{%
\isaconst{wft}\ {\isacharparenleft}{\kern0pt}\isactrlbold {\isasymnot}\isactrlbold A\ \isactrlbold {\isasymcdot}\ \isaconst{ofam}\ \isavar{x}{\isacharparenright}{\kern0pt}}%
}%
\SNIP{Hybrids-Paper-Statements:thm:rsx-H-val+1-0}{%
\isakeywordONE{thm}\isamarkupfalse%
\ rsx{\isacharunderscore}{\kern0pt}H{\isacharunderscore}{\kern0pt}val%
\isanewline%
}%
\SNIP{Hybrids-Paper-Statements:thm:rsx-H-val+1-1}{%
\isa{{\isasymexists}\isabound{s}{\isachardot}{\kern0pt}\ \isaconst{osr}\ \isabound{s}\ {\isacharparenleft}{\kern0pt}\isaconst{rsxH}\ \isavar{x}\ \isactrlbold {\isasymcdot}\ {\isacharparenleft}{\kern0pt}\isactrlbold n\isavar{k}{\isacharparenright}{\kern0pt}{\isacharparenright}{\kern0pt}\ {\isacharparenleft}{\kern0pt}\isaconst{sfApp}\ {\isasymlangle}\isavar{x}{\isacharcomma}{\kern0pt}\isavar{x}{\isasymrangle}\ \isavar{k}{\isacharparenright}{\kern0pt}}%
}%
\SNIP{Hybrids-Paper-Statements:thm:rsx-app+1-0}{%
\isakeywordONE{thm}\isamarkupfalse%
\ rsx{\isacharunderscore}{\kern0pt}app%
\isanewline%
}%
\SNIP{Hybrids-Paper-Statements:thm:rsx-app+1-1}{%
\isa{\isaconst{osr}\ \isavar{s}\ {\isacharparenleft}{\kern0pt}\isaconst{bsub}\ {\isacharparenleft}{\kern0pt}\isactrlbold n\isavar{k}{\isacharparenright}{\kern0pt}\ {\isacharparenleft}{\kern0pt}\isaconst{rsxC}\ \isavar{x}{\isacharparenright}{\kern0pt}{\isacharparenright}{\kern0pt}\ \isavar{r}\ {\isasymLongrightarrow}\ \isaconst{osr}\ {\isacharparenleft}{\kern0pt}\isaconst{Suc}\ {\isacharparenleft}{\kern0pt}\isaconst{Suc}\ {\isacharparenleft}{\kern0pt}\isaconst{Suc}\ \isavar{s}{\isacharparenright}{\kern0pt}{\isacharparenright}{\kern0pt}{\isacharparenright}{\kern0pt}\ {\isacharparenleft}{\kern0pt}\isaconst{rsxW}\ \isavar{x}\ \isactrlbold {\isasymcdot}\ \isaconst{rsxW}\ \isavar{x}\ \isactrlbold {\isasymcdot}\ {\isacharparenleft}{\kern0pt}\isactrlbold n\isavar{k}{\isacharparenright}{\kern0pt}{\isacharparenright}{\kern0pt}\ \isavar{r}}%
}%
\SNIP{Hybrids-Paper-Statements:thm:rsx-closed-T+1-0}{%
\isakeywordONE{thm}\isamarkupfalse%
\ rsx{\isacharunderscore}{\kern0pt}closed{\isacharunderscore}{\kern0pt}T%
\isanewline%
}%
\SNIP{Hybrids-Paper-Statements:thm:rsx-closed-T+1-1}{%
\isa{\isaconst{Syntax{\isacharunderscore}{\kern0pt}Term{\isachardot}{\kern0pt}closed}\ {\isacharparenleft}{\kern0pt}\isaconst{rsxT}\ \isavar{x}{\isacharparenright}{\kern0pt}}%
}%
\SNIP{Hybrids-Paper-Statements:thm:rsx-eq-val+1-0}{%
\isakeywordONE{thm}\isamarkupfalse%
\ rsx{\isacharunderscore}{\kern0pt}eq{\isacharunderscore}{\kern0pt}val%
\isanewline%
}%
\SNIP{Hybrids-Paper-Statements:thm:rsx-eq-val+1-1}{%
\isa{{\isasymexists}\isabound{s}{\isachardot}{\kern0pt}\ \isaconst{osr}\ \isabound{s}\ {\isacharparenleft}{\kern0pt}\isaconst{rsxH}\ \isavar{x}\ \isactrlbold {\isasymcdot}\ {\isacharparenleft}{\kern0pt}\isactrlbold n\isavar{k}{\isacharparenright}{\kern0pt}\ \isactrlbold {\isacharequal}{\kern0pt}\ \isactrlbold n\isavar{j}{\isacharparenright}{\kern0pt}\ {\isasymlbrace}\isaconst{sfApp}\ {\isasymlangle}\isavar{x}{\isacharcomma}{\kern0pt}\isavar{x}{\isasymrangle}\ \isavar{k}\ {\isacharequal}{\kern0pt}\ \isavar{j}{\isasymrbrace}}%
}%
\SNIP{Hybrids-Paper-Statements:thm:rsx-false+1-0}{%
\isakeywordONE{thm}\isamarkupfalse%
\ rsx{\isacharunderscore}{\kern0pt}false%
\isanewline%
}%
\SNIP{Hybrids-Paper-Statements:thm:rsx-false+1-1}{%
\isa{{\isasymlbrakk}{\isasymforall}\isabound{j}{\isachardot}{\kern0pt}\ \isaconst{sfApp}\ {\isasymlangle}\isavar{x}{\isacharcomma}{\kern0pt}\isavar{x}{\isasymrangle}\ \isabound{j}\ {\isasymnoteq}\ \isaconst{Suc}\ {\isadigit{0}}{\isacharsemicolon}{\kern0pt}\ \isaconst{sfApp}\ {\isasymlangle}\isavar{x}{\isacharcomma}{\kern0pt}\isavar{x}{\isasymrangle}\ {\isacharparenleft}{\kern0pt}\isavar{k}\ {\isacharplus}{\kern0pt}\ \isavar{d}{\isacharparenright}{\kern0pt}\ {\isacharequal}{\kern0pt}\ \isaconst{Suc}\ {\isacharparenleft}{\kern0pt}\isaconst{Suc}\ {\isadigit{0}}{\isacharparenright}{\kern0pt}{\isasymrbrakk}\ {\isasymLongrightarrow}\ {\isasymexists}\isabound{s}{\isachardot}{\kern0pt}\ \isaconst{osr}\ \isabound{s}\ {\isacharparenleft}{\kern0pt}\isaconst{rsxW}\ \isavar{x}\ \isactrlbold {\isasymcdot}\ \isaconst{rsxW}\ \isavar{x}\ \isactrlbold {\isasymcdot}\ {\isacharparenleft}{\kern0pt}\isactrlbold n\isavar{k}{\isacharparenright}{\kern0pt}{\isacharparenright}{\kern0pt}\ {\isasymlbrace}\isaconst{False}{\isasymrbrace}}%
}%
\SNIP{Hybrids-Paper-Statements:thm:rsx-hev-WW+1-0}{%
\isakeywordONE{thm}\isamarkupfalse%
\ rsx{\isacharunderscore}{\kern0pt}hev{\isacharunderscore}{\kern0pt}WW%
\isanewline%
}%
\SNIP{Hybrids-Paper-Statements:thm:rsx-hev-WW+1-1}{%
\isa{\isaconst{hev}\ {\isacharparenleft}{\kern0pt}\isaconst{Suc}\ {\isacharparenleft}{\kern0pt}\isaconst{Suc}\ \isavar{s}{\isacharparenright}{\kern0pt}{\isacharparenright}{\kern0pt}\ {\isacharparenleft}{\kern0pt}\isaconst{rsxW}\ \isavar{x}\ \isactrlbold {\isasymcdot}\ \isaconst{rsxW}\ \isavar{x}{\isacharparenright}{\kern0pt}\ {\isacharparenleft}{\kern0pt}\isaconst{rhLam}\ {\isacharparenleft}{\kern0pt}\isaconst{rsxC}\ \isavar{x}{\isacharparenright}{\kern0pt}{\isacharparenright}{\kern0pt}}%
}%
\SNIP{Hybrids-Paper-Statements:thm:rsx-true+1-0}{%
\isakeywordONE{thm}\isamarkupfalse%
\ rsx{\isacharunderscore}{\kern0pt}true%
\isanewline%
}%
\SNIP{Hybrids-Paper-Statements:thm:rsx-true+1-1}{%
\isa{{\isasymlbrakk}{\isasymforall}\isabound{j}{\isachardot}{\kern0pt}\ \isaconst{sfApp}\ {\isasymlangle}\isavar{x}{\isacharcomma}{\kern0pt}\isavar{x}{\isasymrangle}\ \isabound{j}\ {\isasymnoteq}\ \isaconst{Suc}\ {\isacharparenleft}{\kern0pt}\isaconst{Suc}\ {\isadigit{0}}{\isacharparenright}{\kern0pt}{\isacharsemicolon}{\kern0pt}\ \isaconst{sfApp}\ {\isasymlangle}\isavar{x}{\isacharcomma}{\kern0pt}\isavar{x}{\isasymrangle}\ {\isacharparenleft}{\kern0pt}\isavar{k}\ {\isacharplus}{\kern0pt}\ \isavar{d}{\isacharparenright}{\kern0pt}\ {\isacharequal}{\kern0pt}\ \isaconst{Suc}\ {\isadigit{0}}{\isasymrbrakk}\ {\isasymLongrightarrow}\ {\isasymexists}\isabound{s}{\isachardot}{\kern0pt}\ \isaconst{osr}\ \isabound{s}\ {\isacharparenleft}{\kern0pt}\isaconst{rsxW}\ \isavar{x}\ \isactrlbold {\isasymcdot}\ \isaconst{rsxW}\ \isavar{x}\ \isactrlbold {\isasymcdot}\ {\isacharparenleft}{\kern0pt}\isactrlbold n\isavar{k}{\isacharparenright}{\kern0pt}{\isacharparenright}{\kern0pt}\ {\isasymlbrace}\isaconst{True}{\isasymrbrace}}%
}%
\SNIP{Hybrids-Paper-Statements:thm:rsx-wft-T+1-0}{%
\isakeywordONE{thm}\isamarkupfalse%
\ rsx{\isacharunderscore}{\kern0pt}wft{\isacharunderscore}{\kern0pt}T%
\isanewline%
}%
\SNIP{Hybrids-Paper-Statements:thm:rsx-wft-T+1-1}{%
\isa{\isaconst{wft}\ {\isacharparenleft}{\kern0pt}\isaconst{rsxT}\ \isavar{x}{\isacharparenright}{\kern0pt}}%
}%
\SNIP{Hybrids-Paper-Statements:thm:sri-bad-lv-fails+1-0}{%
\isakeywordONE{thm}\isamarkupfalse%
\ sri{\isacharunderscore}{\kern0pt}bad{\isacharunderscore}{\kern0pt}lv{\isacharunderscore}{\kern0pt}fails%
\isanewline%
}%
\SNIP{Hybrids-Paper-Statements:thm:sri-bad-lv-fails+1-1}{%
\isa{\isaconst{sri{\isacharunderscore}{\kern0pt}ok}\ {\isacharbraceleft}{\kern0pt}{\isadigit{1}}{\isadigit{0}}{\isacharbraceright}{\kern0pt}\ {\isacharparenleft}{\kern0pt}{\isasymlambda}\isabound{j}{\isachardot}{\kern0pt}\ \isavar{lv}\ \isabound{j}\ {\isacharless}{\kern0pt}\ \isavar{lv}\ {\isadigit{1}}{\isadigit{0}}{\isacharparenright}{\kern0pt}\ \isactrlbold {\isadigit{0}}\ {\isasymand}\ {\isasymnot}\ \isaconst{sri{\isacharunderscore}{\kern0pt}ok}\ {\isacharbraceleft}{\kern0pt}{\isadigit{1}}{\isadigit{0}}{\isacharbraceright}{\kern0pt}\ {\isacharparenleft}{\kern0pt}{\isasymlambda}\isabound{j}{\isachardot}{\kern0pt}\ \isavar{lv}\ \isabound{j}\ {\isacharless}{\kern0pt}\ \isavar{lv}\ {\isadigit{1}}{\isadigit{0}}{\isacharparenright}{\kern0pt}\ {\isacharparenleft}{\kern0pt}\isaconst{sri{\isacharunderscore}{\kern0pt}bad{\isacharunderscore}{\kern0pt}ante}\ {\isadigit{1}}{\isadigit{0}}\ {\isacharbrackleft}{\kern0pt}\isactrlbold {\isadigit{0}}{\isacharbrackright}{\kern0pt}{\isacharparenright}{\kern0pt}}%
}%
\SNIP{Hybrids-Paper-Statements:thm:sri-bad-not-gd-num+1-0}{%
\isakeywordONE{thm}\isamarkupfalse%
\ sri{\isacharunderscore}{\kern0pt}bad{\isacharunderscore}{\kern0pt}not{\isacharunderscore}{\kern0pt}gd{\isacharunderscore}{\kern0pt}num%
\isanewline%
}%
\SNIP{Hybrids-Paper-Statements:thm:sri-bad-not-gd-num+1-1}{%
\isa{{\isasymnot}\ \isaconst{sri{\isacharunderscore}{\kern0pt}gd}\ \isaconst{sri{\isacharunderscore}{\kern0pt}nlt}\ \isaconst{sri{\isacharunderscore}{\kern0pt}nR}\ {\isacharbraceleft}{\kern0pt}{\isadigit{1}}{\isadigit{0}}{\isacharbraceright}{\kern0pt}\ \isavar{rk}\ {\isacharparenleft}{\kern0pt}{\isasymlambda}{\isacharunderscore}{\kern0pt}{\isachardot}{\kern0pt}\ {\isadigit{1}}{\isacharparenright}{\kern0pt}\ {\isacharparenleft}{\kern0pt}\isavar{rk}\ {\isadigit{1}}{\isadigit{0}}{\isacharparenright}{\kern0pt}\ \isavar{n}\ {\isacharbraceleft}{\kern0pt}{\isacharbraceright}{\kern0pt}\ {\isacharbraceleft}{\kern0pt}{\isacharbraceright}{\kern0pt}\ {\isacharparenleft}{\kern0pt}\isaconst{sri{\isacharunderscore}{\kern0pt}bad{\isacharunderscore}{\kern0pt}ante}\ {\isadigit{1}}{\isadigit{0}}\ {\isacharbrackleft}{\kern0pt}\isactrlbold n\isavar{n}{\isacharbrackright}{\kern0pt}{\isacharparenright}{\kern0pt}}%
}%
\SNIP{Hybrids-Paper-Statements:thm:sri-gcalc-sig-strip-noX+1-0}{%
\isakeywordONE{thm}\isamarkupfalse%
\ sri{\isacharunderscore}{\kern0pt}gcalc{\isacharunderscore}{\kern0pt}sig{\isacharunderscore}{\kern0pt}strip{\isacharunderscore}{\kern0pt}noX%
\isanewline%
}%
\SNIP{Hybrids-Paper-Statements:thm:sri-gcalc-sig-strip-noX+1-1}{%
\isa{\isaconst{sri{\isacharunderscore}{\kern0pt}tab}\ \isavar{slt}\ \isavar{sR}\ \isavar{E}\ \isavar{ar}\ \isavar{lv}\ \isavar{ante}\ {\isasymLongrightarrow}\ \isaconst{gcalc{\isacharunderscore}{\kern0pt}sig{\isacharunderscore}{\kern0pt}strip}\ {\isacharparenleft}{\kern0pt}\isaconst{wftx}\ \isavar{E}{\isacharparenright}{\kern0pt}\ {\isacharparenleft}{\kern0pt}\isaconst{hstepx}\ \isavar{E}{\isacharparenright}{\kern0pt}\ {\isacharparenleft}{\kern0pt}\isaconst{prf{\isacharunderscore}{\kern0pt}derives{\isachardot}{\kern0pt}entails}\ {\isacharparenleft}{\kern0pt}\isaconst{sri{\isacharunderscore}{\kern0pt}host{\isachardot}{\kern0pt}sri{\isacharunderscore}{\kern0pt}derives}\ \isavar{E}\ \isavar{ar}\ \isavar{ante}\ \isaconst{sri{\isacharunderscore}{\kern0pt}noX}\ \isavar{bnd}{\isacharparenright}{\kern0pt}{\isacharparenright}{\kern0pt}}%
}%
\SNIP{Hybrids-Paper-Statements:thm:sri-gd-app-inv+1-0}{%
\isakeywordONE{thm}\isamarkupfalse%
\ sri{\isacharunderscore}{\kern0pt}gd{\isacharunderscore}{\kern0pt}app{\isacharunderscore}{\kern0pt}inv%
\isanewline%
}%
\SNIP{Hybrids-Paper-Statements:thm:sri-gd-app-inv+1-1}{%
\isa{\isaconst{sri{\isacharunderscore}{\kern0pt}gd}\ \isavar{slt}\ \isavar{sR}\ \isavar{E}\ \isavar{rk}\ \isavar{ar}\ \isavar{r{\isadigit{0}}{\isachardot}{\kern0pt}{\isadigit{0}}}\ \isavar{{\isasymbeta}}\ \isavar{N}\ \isavar{M}\ {\isacharparenleft}{\kern0pt}\isavar{t}\ \isactrlbold {\isasymcdot}\ \isavar{u}{\isacharparenright}{\kern0pt}\ {\isasymLongrightarrow}\ \isaconst{sri{\isacharunderscore}{\kern0pt}gd}\ \isavar{slt}\ \isavar{sR}\ \isavar{E}\ \isavar{rk}\ \isavar{ar}\ \isavar{r{\isadigit{0}}{\isachardot}{\kern0pt}{\isadigit{0}}}\ \isavar{{\isasymbeta}}\ \isavar{N}\ \isavar{M}\ \isavar{t}\ {\isasymand}\ \isaconst{sri{\isacharunderscore}{\kern0pt}gd}\ \isavar{slt}\ \isavar{sR}\ \isavar{E}\ \isavar{rk}\ \isavar{ar}\ \isavar{r{\isadigit{0}}{\isachardot}{\kern0pt}{\isadigit{0}}}\ \isavar{{\isasymbeta}}\ \isavar{N}\ \isavar{M}\ \isavar{u}\ {\isasymor}\ \isavar{t}\ {\isacharequal}{\kern0pt}\ \isactrlbold A\ {\isasymand}\ {\isacharparenleft}{\kern0pt}{\isasymexists}\isabound{b}{\isachardot}{\kern0pt}\ \isavar{u}\ {\isacharequal}{\kern0pt}\ \isactrlbold {\isasymlambda}\isabound{b}\ {\isasymand}\ \isaconst{sri{\isacharunderscore}{\kern0pt}gd}\ \isavar{slt}\ \isavar{sR}\ \isavar{E}\ \isavar{rk}\ \isavar{ar}\ \isavar{r{\isadigit{0}}{\isachardot}{\kern0pt}{\isadigit{0}}}\ \isavar{{\isasymbeta}}\ {\isacharparenleft}{\kern0pt}\isaconst{insert}\ {\isadigit{0}}\ {\isacharparenleft}{\kern0pt}\isaconst{Suc}\ {\isacharbackquote}{\kern0pt}\ \isavar{N}{\isacharparenright}{\kern0pt}{\isacharparenright}{\kern0pt}\ {\isacharparenleft}{\kern0pt}\isaconst{Suc}\ {\isacharbackquote}{\kern0pt}\ \isavar{M}{\isacharparenright}{\kern0pt}\ \isabound{b}{\isacharparenright}{\kern0pt}\ {\isasymor}\ {\isacharparenleft}{\kern0pt}{\isasymexists}\isabound{b}\ \isabound{k}{\isachardot}{\kern0pt}\ \isavar{t}\ {\isacharequal}{\kern0pt}\ \isactrlbold {\isasymlambda}\isabound{b}\ {\isasymand}\ \isavar{u}\ {\isacharequal}{\kern0pt}\ \isactrlbold n\isabound{k}\ {\isasymand}\ \isaconst{sri{\isacharunderscore}{\kern0pt}gd}\ \isavar{slt}\ \isavar{sR}\ \isavar{E}\ \isavar{rk}\ \isavar{ar}\ \isavar{r{\isadigit{0}}{\isachardot}{\kern0pt}{\isadigit{0}}}\ \isavar{{\isasymbeta}}\ {\isacharparenleft}{\kern0pt}\isaconst{insert}\ {\isadigit{0}}\ {\isacharparenleft}{\kern0pt}\isaconst{Suc}\ {\isacharbackquote}{\kern0pt}\ \isavar{N}{\isacharparenright}{\kern0pt}{\isacharparenright}{\kern0pt}\ {\isacharparenleft}{\kern0pt}\isaconst{Suc}\ {\isacharbackquote}{\kern0pt}\ \isavar{M}{\isacharparenright}{\kern0pt}\ \isabound{b}{\isacharparenright}{\kern0pt}\ {\isasymor}\ {\isacharparenleft}{\kern0pt}{\isasymexists}\isabound{j}{\isachardot}{\kern0pt}\ \isavar{t}\ {\isacharequal}{\kern0pt}\ \isaconst{trmOpr}\ \isabound{j}\ {\isadigit{0}}\ {\isacharbrackleft}{\kern0pt}{\isacharbrackright}{\kern0pt}\ {\isasymand}\ \isabound{j}\ {\isasymin}\ \isavar{E}\ {\isasymand}\ \isavar{rk}\ \isabound{j}\ {\isacharequal}{\kern0pt}\ \isavar{r{\isadigit{0}}{\isachardot}{\kern0pt}{\isadigit{0}}}\ {\isasymand}\ {\isadigit{0}}\ {\isacharless}{\kern0pt}\ \isavar{ar}\ \isabound{j}\ {\isasymand}\ \isaconst{sri{\isacharunderscore}{\kern0pt}low}\ {\isacharparenleft}{\kern0pt}\isavar{slt}\ \isavar{r{\isadigit{0}}{\isachardot}{\kern0pt}{\isadigit{0}}}{\isacharparenright}{\kern0pt}\ \isavar{{\isasymbeta}}\ \isavar{M}\ \isavar{u}{\isacharparenright}{\kern0pt}}%
}%
\SNIP{Hybrids-Paper-Statements:thm:sri-gd-mono+1-0}{%
\isakeywordONE{thm}\isamarkupfalse%
\ sri{\isacharunderscore}{\kern0pt}gd{\isacharunderscore}{\kern0pt}mono%
\isanewline%
}%
\SNIP{Hybrids-Paper-Statements:thm:sri-gd-mono+1-1}{%
\isa{{\isasymlbrakk}\isaconst{sri{\isacharunderscore}{\kern0pt}gd}\ \isavar{slt}\ \isavar{sR}\ \isavar{E}\ \isavar{rk}\ \isavar{ar}\ \isavar{r{\isadigit{0}}{\isachardot}{\kern0pt}{\isadigit{0}}}\ \isavar{{\isasymbeta}}\ \isavar{N}\ \isavar{M}\ \isavar{t}{\isacharsemicolon}{\kern0pt}\ \isavar{N}\ {\isasymsubseteq}\ \isavar{N{\isacharprime}{\kern0pt}}{\isacharsemicolon}{\kern0pt}\ \isavar{M}\ {\isasymsubseteq}\ \isavar{M{\isacharprime}{\kern0pt}}{\isasymrbrakk}\ {\isasymLongrightarrow}\ \isaconst{sri{\isacharunderscore}{\kern0pt}gd}\ \isavar{slt}\ \isavar{sR}\ \isavar{E}\ \isavar{rk}\ \isavar{ar}\ \isavar{r{\isadigit{0}}{\isachardot}{\kern0pt}{\isadigit{0}}}\ \isavar{{\isasymbeta}}\ \isavar{N{\isacharprime}{\kern0pt}}\ \isavar{M{\isacharprime}{\kern0pt}}\ \isavar{t}}%
}%
\SNIP{Hybrids-Paper-Statements:thm:sri-gd-ok+1-0}{%
\isakeywordONE{thm}\isamarkupfalse%
\ sri{\isacharunderscore}{\kern0pt}gd{\isacharunderscore}{\kern0pt}ok%
\isanewline%
}%
\SNIP{Hybrids-Paper-Statements:thm:sri-gd-ok+1-1}{%
\isa{\isaconst{sri{\isacharunderscore}{\kern0pt}ok}\ \isavar{E}\ {\isacharparenleft}{\kern0pt}{\isasymlambda}\isabound{j}{\isachardot}{\kern0pt}\ \isavar{rk}\ \isabound{j}\ {\isacharless}{\kern0pt}\ \isavar{r{\isadigit{0}}{\isachardot}{\kern0pt}{\isadigit{0}}}{\isacharparenright}{\kern0pt}\ \isavar{t}\ {\isasymLongrightarrow}\ \isaconst{sri{\isacharunderscore}{\kern0pt}gd}\ \isavar{slt}\ \isavar{sR}\ \isavar{E}\ \isavar{rk}\ \isavar{ar}\ \isavar{r{\isadigit{0}}{\isachardot}{\kern0pt}{\isadigit{0}}}\ \isavar{{\isasymbeta}}\ \isavar{N}\ \isavar{M}\ \isavar{t}}%
}%
\SNIP{Hybrids-Paper-Statements:thm:sri-host-scanI+1-0}{%
\isakeywordONE{thm}\isamarkupfalse%
\ sri{\isacharunderscore}{\kern0pt}host{\isacharunderscore}{\kern0pt}scanI%
\isanewline%
}%
\SNIP{Hybrids-Paper-Statements:thm:sri-host-scanI+1-1}{%
\isa{{\isasymlbrakk}\isaconst{sri{\isacharunderscore}{\kern0pt}ord}\ \isavar{sR}{\isacharsemicolon}{\kern0pt}\ {\isasymAnd}\isabound{k}{\isachardot}{\kern0pt}\ \isabound{k}\ {\isasymin}\ \isavar{E}\ {\isasymLongrightarrow}\ {\isadigit{1}}{\isadigit{0}}\ {\isasymle}\ \isabound{k}{\isacharsemicolon}{\kern0pt}\ {\isasymAnd}\isabound{k}\ \isabound{ts}\ \isabound{{\isasymsigma}}{\isachardot}{\kern0pt}\ {\isasymlbrakk}\isabound{k}\ {\isasymin}\ \isavar{E}{\isacharsemicolon}{\kern0pt}\ \isaconst{length}\ \isabound{ts}\ {\isacharequal}{\kern0pt}\ \isavar{ar}\ \isabound{k}{\isasymrbrakk}\ {\isasymLongrightarrow}\ \isabound{{\isasymsigma}}\ {\isasymdownharpoonleft}\ \isavar{ante}\ \isabound{k}\ \isabound{ts}\ {\isacharequal}{\kern0pt}\ \isavar{ante}\ \isabound{k}\ {\isacharparenleft}{\kern0pt}\isaconst{map}\ {\isacharparenleft}{\kern0pt}{\isacharparenleft}{\kern0pt}{\isasymdownharpoonleft}{\isacharparenright}{\kern0pt}\ \isabound{{\isasymsigma}}{\isacharparenright}{\kern0pt}\ \isabound{ts}{\isacharparenright}{\kern0pt}{\isacharsemicolon}{\kern0pt}\ {\isasymAnd}\isabound{k}\ \isabound{ts}{\isachardot}{\kern0pt}\ {\isasymlbrakk}\isabound{k}\ {\isasymin}\ \isavar{E}{\isacharsemicolon}{\kern0pt}\ \isaconst{length}\ \isabound{ts}\ {\isacharequal}{\kern0pt}\ \isavar{ar}\ \isabound{k}{\isacharsemicolon}{\kern0pt}\ {\isasymforall}\isabound{t}{\isasymin}\isaconst{set}\ \isabound{ts}{\isachardot}{\kern0pt}\ \isaconst{wftx}\ \isavar{E}\ \isabound{t}{\isasymrbrakk}\ {\isasymLongrightarrow}\ \isaconst{wftx}\ \isavar{E}\ {\isacharparenleft}{\kern0pt}\isavar{ante}\ \isabound{k}\ \isabound{ts}{\isacharparenright}{\kern0pt}{\isacharsemicolon}{\kern0pt}\ {\isasymAnd}\isabound{k}\ \isabound{ts}{\isachardot}{\kern0pt}\ {\isasymlbrakk}\isabound{k}\ {\isasymin}\ \isavar{E}{\isacharsemicolon}{\kern0pt}\ \isaconst{length}\ \isabound{ts}\ {\isacharequal}{\kern0pt}\ \isavar{ar}\ \isabound{k}{\isacharsemicolon}{\kern0pt}\ {\isasymforall}\isabound{t}{\isasymin}\isaconst{set}\ \isabound{ts}{\isachardot}{\kern0pt}\ \isaconst{sri{\isacharunderscore}{\kern0pt}ok}\ \isavar{E}\ {\isacharparenleft}{\kern0pt}{\isasymlambda}\isabound{j}{\isachardot}{\kern0pt}\ \isavar{lv}\ \isabound{j}\ {\isacharless}{\kern0pt}\ \isavar{lv}\ \isabound{k}{\isacharparenright}{\kern0pt}\ \isabound{t}{\isasymrbrakk}\ {\isasymLongrightarrow}\ \isaconst{sri{\isacharunderscore}{\kern0pt}ok}\ \isavar{E}\ {\isacharparenleft}{\kern0pt}{\isasymlambda}\isabound{j}{\isachardot}{\kern0pt}\ \isavar{lv}\ \isabound{j}\ {\isacharless}{\kern0pt}\ \isavar{lv}\ \isabound{k}{\isacharparenright}{\kern0pt}\ {\isacharparenleft}{\kern0pt}\isavar{ante}\ \isabound{k}\ \isabound{ts}{\isacharparenright}{\kern0pt}{\isacharsemicolon}{\kern0pt}\ {\isasymAnd}\isabound{P}\ \isabound{P{\isacharprime}{\kern0pt}}\ \isabound{{\isasymGamma}}\ \isabound{c}{\isachardot}{\kern0pt}\ {\isasymlbrakk}\isaconst{set}\ \isabound{P}\ {\isasymsubseteq}\ \isaconst{set}\ \isabound{P{\isacharprime}{\kern0pt}}{\isacharsemicolon}{\kern0pt}\ \isavar{X}\ \isabound{P}\ \isabound{{\isasymGamma}}\ \isabound{c}{\isasymrbrakk}\ {\isasymLongrightarrow}\ \isavar{X}\ \isabound{P{\isacharprime}{\kern0pt}}\ \isabound{{\isasymGamma}}\ \isabound{c}{\isacharsemicolon}{\kern0pt}\ {\isasymAnd}\isabound{P}\ \isabound{{\isasymGamma}}\ \isabound{c}{\isachardot}{\kern0pt}\ {\isasymlbrakk}{\isasymAnd}\isabound{{\isasymGamma}{\isacharprime}{\kern0pt}}\ \isabound{c{\isacharprime}{\kern0pt}}{\isachardot}{\kern0pt}\ \isabound{P}\ {\isasymC}{\isasymlbrakk}\isabound{{\isasymGamma}{\isacharprime}{\kern0pt}}\ {\isasymturnstile}\ \isabound{c{\isacharprime}{\kern0pt}}{\isasymrbrakk}\ {\isasymLongrightarrow}\ \isaconst{wftx}\ \isavar{E}\ \isabound{c{\isacharprime}{\kern0pt}}{\isacharsemicolon}{\kern0pt}\ \isavar{X}\ \isabound{P}\ \isabound{{\isasymGamma}}\ \isabound{c}{\isasymrbrakk}\ {\isasymLongrightarrow}\ \isaconst{wftx}\ \isavar{E}\ \isabound{c}{\isasymrbrakk}\ {\isasymLongrightarrow}\ \isaconst{sri{\isacharunderscore}{\kern0pt}host}\ \isavar{slt}\ \isavar{sR}\ \isavar{E}\ \isavar{ar}\ \isavar{lv}\ \isavar{ante}\ \isavar{X}}%
}%
\SNIP{Hybrids-Paper-Statements:thm:sri-ok-wftI+1-0}{%
\isakeywordONE{thm}\isamarkupfalse%
\ sri{\isacharunderscore}{\kern0pt}ok{\isacharunderscore}{\kern0pt}wftI%
\isanewline%
}%
\SNIP{Hybrids-Paper-Statements:thm:sri-ok-wftI+1-1}{%
\isa{{\isasymlbrakk}{\isasymAnd}\isabound{k}{\isachardot}{\kern0pt}\ \isabound{k}\ {\isasymin}\ \isavar{E}\ {\isasymLongrightarrow}\ {\isadigit{1}}{\isadigit{0}}\ {\isasymle}\ \isabound{k}{\isacharsemicolon}{\kern0pt}\ \isaconst{wft}\ \isavar{t}{\isasymrbrakk}\ {\isasymLongrightarrow}\ \isaconst{sri{\isacharunderscore}{\kern0pt}ok}\ \isavar{E}\ \isavar{P}\ \isavar{t}}%
}%
\SNIP{Hybrids-Paper-Statements:thm:sri-tab-tiny+1-0}{%
\isakeywordONE{thm}\isamarkupfalse%
\ sri{\isacharunderscore}{\kern0pt}tab{\isacharunderscore}{\kern0pt}tiny%
\isanewline%
}%
\SNIP{Hybrids-Paper-Statements:thm:sri-tab-tiny+1-1}{%
\isa{\isaconst{sri{\isacharunderscore}{\kern0pt}tab}\ \isaconst{sri{\isacharunderscore}{\kern0pt}nlt}\ \isaconst{sri{\isacharunderscore}{\kern0pt}nR}\ {\isacharbraceleft}{\kern0pt}{\isadigit{1}}{\isadigit{0}}{\isacharbraceright}{\kern0pt}\ {\isacharparenleft}{\kern0pt}{\isasymlambda}{\isacharunderscore}{\kern0pt}{\isachardot}{\kern0pt}\ {\isadigit{1}}{\isacharparenright}{\kern0pt}\ {\isacharparenleft}{\kern0pt}{\isasymlambda}{\isacharunderscore}{\kern0pt}{\isachardot}{\kern0pt}\ {\isadigit{0}}{\isacharparenright}{\kern0pt}\ \isaconst{sri{\isacharunderscore}{\kern0pt}tiny{\isacharunderscore}{\kern0pt}ante}}%
}%
\SNIP{Hybrids-Paper-Statements:thm:sri-tiny-bad-not-derivable+1-0}{%
\isakeywordONE{thm}\isamarkupfalse%
\ sri{\isacharunderscore}{\kern0pt}tiny{\isacharunderscore}{\kern0pt}bad{\isacharunderscore}{\kern0pt}not{\isacharunderscore}{\kern0pt}derivable%
\isanewline%
}%
\SNIP{Hybrids-Paper-Statements:thm:sri-tiny-bad-not-derivable+1-1}{%
\isa{{\isasymnot}\ \isaconst{prf{\isacharunderscore}{\kern0pt}derives{\isachardot}{\kern0pt}entails}\ {\isacharparenleft}{\kern0pt}\isaconst{sri{\isacharunderscore}{\kern0pt}host{\isachardot}{\kern0pt}sri{\isacharunderscore}{\kern0pt}derives}\ {\isacharbraceleft}{\kern0pt}{\isadigit{1}}{\isadigit{0}}{\isacharbraceright}{\kern0pt}\ {\isacharparenleft}{\kern0pt}{\isasymlambda}{\isacharunderscore}{\kern0pt}{\isachardot}{\kern0pt}\ {\isadigit{1}}{\isacharparenright}{\kern0pt}\ \isaconst{sri{\isacharunderscore}{\kern0pt}tiny{\isacharunderscore}{\kern0pt}ante}\ \isaconst{sri{\isacharunderscore}{\kern0pt}noX}\ {\isacharparenleft}{\kern0pt}{\isasymlambda}{\isacharunderscore}{\kern0pt}\ {\isacharunderscore}{\kern0pt}{\isachardot}{\kern0pt}\ {\isacharbrackleft}{\kern0pt}{\isacharbrackright}{\kern0pt}{\isacharparenright}{\kern0pt}{\isacharparenright}{\kern0pt}\ {\isacharbraceleft}{\kern0pt}{\isacharbar}{\kern0pt}{\isacharbar}{\kern0pt}{\isacharbraceright}{\kern0pt}\ \isaconst{sri{\isacharunderscore}{\kern0pt}tiny{\isacharunderscore}{\kern0pt}bad}}%
}%
\SNIP{Hybrids-Paper-Statements:thm:sri-tiny-true-iff+1-0}{%
\isakeywordONE{thm}\isamarkupfalse%
\ sri{\isacharunderscore}{\kern0pt}tiny{\isacharunderscore}{\kern0pt}true{\isacharunderscore}{\kern0pt}iff%
\isanewline%
}%
\SNIP{Hybrids-Paper-Statements:thm:sri-tiny-true-iff+1-1}{%
\isa{\isaconst{prf{\isacharunderscore}{\kern0pt}derives{\isachardot}{\kern0pt}entails}\ {\isacharparenleft}{\kern0pt}\isaconst{sri{\isacharunderscore}{\kern0pt}host{\isachardot}{\kern0pt}sri{\isacharunderscore}{\kern0pt}derives}\ {\isacharbraceleft}{\kern0pt}{\isadigit{1}}{\isadigit{0}}{\isacharbraceright}{\kern0pt}\ {\isacharparenleft}{\kern0pt}{\isasymlambda}{\isacharunderscore}{\kern0pt}{\isachardot}{\kern0pt}\ {\isadigit{1}}{\isacharparenright}{\kern0pt}\ \isaconst{sri{\isacharunderscore}{\kern0pt}tiny{\isacharunderscore}{\kern0pt}ante}\ \isaconst{sri{\isacharunderscore}{\kern0pt}noX}\ {\isacharparenleft}{\kern0pt}{\isasymlambda}{\isacharunderscore}{\kern0pt}\ {\isacharunderscore}{\kern0pt}{\isachardot}{\kern0pt}\ {\isacharbrackleft}{\kern0pt}{\isacharbrackright}{\kern0pt}{\isacharparenright}{\kern0pt}{\isacharparenright}{\kern0pt}\ {\isacharbraceleft}{\kern0pt}{\isacharbar}{\kern0pt}{\isacharbar}{\kern0pt}{\isacharbraceright}{\kern0pt}\ \isaconst{sri{\isacharunderscore}{\kern0pt}tiny{\isacharunderscore}{\kern0pt}F}\ {\isacharequal}{\kern0pt}\ {\isacharparenleft}{\kern0pt}{\isasymexists}\isabound{s}{\isachardot}{\kern0pt}\ \isaconst{sri{\isacharunderscore}{\kern0pt}host{\isachardot}{\kern0pt}rko}\ {\isacharbraceleft}{\kern0pt}{\isadigit{1}}{\isadigit{0}}{\isacharbraceright}{\kern0pt}\ {\isacharparenleft}{\kern0pt}{\isasymlambda}{\isacharunderscore}{\kern0pt}{\isachardot}{\kern0pt}\ {\isadigit{1}}{\isacharparenright}{\kern0pt}\ {\isacharparenleft}{\kern0pt}{\isasymlambda}{\isacharunderscore}{\kern0pt}{\isachardot}{\kern0pt}\ {\isadigit{0}}{\isacharparenright}{\kern0pt}\ \isaconst{sri{\isacharunderscore}{\kern0pt}tiny{\isacharunderscore}{\kern0pt}ante}\ \isaconst{sri{\isacharunderscore}{\kern0pt}noX}\ {\isacharparenleft}{\kern0pt}{\isasymlambda}{\isacharunderscore}{\kern0pt}\ {\isacharunderscore}{\kern0pt}{\isachardot}{\kern0pt}\ {\isacharbrackleft}{\kern0pt}{\isacharbrackright}{\kern0pt}{\isacharparenright}{\kern0pt}\ {\isacharparenleft}{\kern0pt}\isaconst{sri{\isacharunderscore}{\kern0pt}host{\isachardot}{\kern0pt}sri{\isacharunderscore}{\kern0pt}L}\ \isaconst{sri{\isacharunderscore}{\kern0pt}nlt}\ {\isacharbraceleft}{\kern0pt}{\isadigit{1}}{\isadigit{0}}{\isacharbraceright}{\kern0pt}\ {\isacharparenleft}{\kern0pt}{\isasymlambda}{\isacharunderscore}{\kern0pt}{\isachardot}{\kern0pt}\ {\isadigit{1}}{\isacharparenright}{\kern0pt}\ {\isacharparenleft}{\kern0pt}{\isasymlambda}{\isacharunderscore}{\kern0pt}{\isachardot}{\kern0pt}\ {\isadigit{0}}{\isacharparenright}{\kern0pt}\ \isaconst{sri{\isacharunderscore}{\kern0pt}tiny{\isacharunderscore}{\kern0pt}ante}\ \isaconst{sri{\isacharunderscore}{\kern0pt}noX}\ {\isacharparenleft}{\kern0pt}{\isasymlambda}{\isacharunderscore}{\kern0pt}\ {\isacharunderscore}{\kern0pt}{\isachardot}{\kern0pt}\ {\isacharbrackleft}{\kern0pt}{\isacharbrackright}{\kern0pt}{\isacharparenright}{\kern0pt}{\isacharparenright}{\kern0pt}\ {\isacharparenleft}{\kern0pt}{\isasymlambda}{\isacharunderscore}{\kern0pt}{\isachardot}{\kern0pt}\ \isaconst{True}{\isacharparenright}{\kern0pt}\ \isabound{s}\ \isaconst{sri{\isacharunderscore}{\kern0pt}tiny{\isacharunderscore}{\kern0pt}F}\ {\isasymlbrace}\isaconst{True}{\isasymrbrace}{\isacharparenright}{\kern0pt}}%
}%
\SNIP{Hybrids-Paper-Statements:thm:sri-two-F-derivable+1-0}{%
\isakeywordONE{thm}\isamarkupfalse%
\ sri{\isacharunderscore}{\kern0pt}two{\isacharunderscore}{\kern0pt}F{\isacharunderscore}{\kern0pt}derivable%
\isanewline%
}%
\SNIP{Hybrids-Paper-Statements:thm:sri-two-F-derivable+1-1}{%
\isa{\isaconst{prf{\isacharunderscore}{\kern0pt}derives{\isachardot}{\kern0pt}entails}\ {\isacharparenleft}{\kern0pt}\isaconst{sri{\isacharunderscore}{\kern0pt}host{\isachardot}{\kern0pt}sri{\isacharunderscore}{\kern0pt}derives}\ {\isacharbraceleft}{\kern0pt}{\isadigit{1}}{\isadigit{0}}{\isacharcomma}{\kern0pt}\ {\isadigit{1}}{\isadigit{1}}{\isacharbraceright}{\kern0pt}\ {\isacharparenleft}{\kern0pt}{\isasymlambda}{\isacharunderscore}{\kern0pt}{\isachardot}{\kern0pt}\ {\isadigit{1}}{\isacharparenright}{\kern0pt}\ \isaconst{sri{\isacharunderscore}{\kern0pt}two{\isacharunderscore}{\kern0pt}ante}\ \isaconst{sri{\isacharunderscore}{\kern0pt}noX}\ {\isacharparenleft}{\kern0pt}{\isasymlambda}{\isacharunderscore}{\kern0pt}\ {\isacharunderscore}{\kern0pt}{\isachardot}{\kern0pt}\ {\isacharbrackleft}{\kern0pt}{\isacharbrackright}{\kern0pt}{\isacharparenright}{\kern0pt}{\isacharparenright}{\kern0pt}\ {\isacharbraceleft}{\kern0pt}{\isacharbar}{\kern0pt}{\isacharbar}{\kern0pt}{\isacharbraceright}{\kern0pt}\ \isaconst{sri{\isacharunderscore}{\kern0pt}two{\isacharunderscore}{\kern0pt}F}}%
}%
\SNIP{Hybrids-Paper-Statements:thm:sri-two-ante-L+1-0}{%
\isakeywordONE{thm}\isamarkupfalse%
\ sri{\isacharunderscore}{\kern0pt}two{\isacharunderscore}{\kern0pt}ante{\isacharunderscore}{\kern0pt}L%
\isanewline%
}%
\SNIP{Hybrids-Paper-Statements:thm:sri-two-ante-L+1-1}{%
\isa{\isaconst{sri{\isacharunderscore}{\kern0pt}host{\isachardot}{\kern0pt}sri{\isacharunderscore}{\kern0pt}L}\ \isaconst{sri{\isacharunderscore}{\kern0pt}nlt}\ {\isacharbraceleft}{\kern0pt}{\isadigit{1}}{\isadigit{0}}{\isacharcomma}{\kern0pt}\ {\isadigit{1}}{\isadigit{1}}{\isacharbraceright}{\kern0pt}\ {\isacharparenleft}{\kern0pt}{\isasymlambda}{\isacharunderscore}{\kern0pt}{\isachardot}{\kern0pt}\ {\isadigit{1}}{\isacharparenright}{\kern0pt}\ \isaconst{sri{\isacharunderscore}{\kern0pt}two{\isacharunderscore}{\kern0pt}lv}\ \isaconst{sri{\isacharunderscore}{\kern0pt}two{\isacharunderscore}{\kern0pt}ante}\ \isaconst{sri{\isacharunderscore}{\kern0pt}noX}\ {\isacharparenleft}{\kern0pt}{\isasymlambda}{\isacharunderscore}{\kern0pt}\ {\isacharunderscore}{\kern0pt}{\isachardot}{\kern0pt}\ {\isacharbrackleft}{\kern0pt}{\isacharbrackright}{\kern0pt}{\isacharparenright}{\kern0pt}\ {\isacharparenleft}{\kern0pt}\isaconst{sri{\isacharunderscore}{\kern0pt}two{\isacharunderscore}{\kern0pt}lv}\ {\isadigit{1}}{\isadigit{1}}{\isacharparenright}{\kern0pt}\ \isaconst{sri{\isacharunderscore}{\kern0pt}two{\isacharunderscore}{\kern0pt}A}}%
}%
\SNIP{Hybrids-Paper-Statements:thm:ir-false-eqE+6-0}{%
\isakeywordONE{thm}\isamarkupfalse%
\ ir{\isacharunderscore}{\kern0pt}false{\isacharunderscore}{\kern0pt}eqE%
\isanewline%
}%
\SNIP{Hybrids-Paper-Statements:thm:ir-false-eqE+6-1}{%
\isa{\isavar{{\isasymGamma}}\ {\isasymturnstile}\ \isavar{a}\ \isactrlbold {\isacharequal}{\kern0pt}\ \isactrlbold n{\isadigit{0}}\ {\isasymLongrightarrow}\ \isavar{{\isasymGamma}}\ {\isasymturnstile}\ \isactrlbold {\isasymnot}\isavar{a}}%
}%
\SNIP{Hybrids-Paper-Statements:thm:ir-false-eqI+6-0}{%
\isakeywordONE{thm}\isamarkupfalse%
\ ir{\isacharunderscore}{\kern0pt}false{\isacharunderscore}{\kern0pt}eqI%
\isanewline%
}%
\SNIP{Hybrids-Paper-Statements:thm:ir-false-eqI+6-1}{%
\isa{\isavar{{\isasymGamma}}\ {\isasymturnstile}\ \isactrlbold {\isasymnot}\isavar{a}\ {\isasymLongrightarrow}\ \isavar{{\isasymGamma}}\ {\isasymturnstile}\ \isavar{a}\ \isactrlbold {\isacharequal}{\kern0pt}\ \isactrlbold n{\isadigit{0}}}%
}%
\SNIP{Hybrids-Paper-Statements:thm:ir-impI1+4-0}{%
\isakeywordONE{thm}\isamarkupfalse%
\ ir{\isacharunderscore}{\kern0pt}impI{\isadigit{1}}%
\isanewline%
}%
\SNIP{Hybrids-Paper-Statements:thm:ir-impI1+4-1}{%
\isa{{\isasymlbrakk}\isavar{{\isasymGamma}}\ {\isasymturnstile}\ \isactrlbold {\isasymnot}\isavar{a}{\isacharsemicolon}{\kern0pt}\ \isaconst{wft}\ \isavar{c}{\isasymrbrakk}\ {\isasymLongrightarrow}\ \isavar{{\isasymGamma}}\ {\isasymturnstile}\ \isavar{a}\ \isactrlbold {\isasymlongrightarrow}\ \isavar{c}}%
}%
\SNIP{Hybrids-Paper-Statements:thm:ir-impI2+4-0}{%
\isakeywordONE{thm}\isamarkupfalse%
\ ir{\isacharunderscore}{\kern0pt}impI{\isadigit{2}}%
\isanewline%
}%
\SNIP{Hybrids-Paper-Statements:thm:ir-impI2+4-1}{%
\isa{{\isasymlbrakk}\isavar{{\isasymGamma}}\ {\isasymturnstile}\ \isavar{c}{\isacharsemicolon}{\kern0pt}\ \isaconst{wft}\ \isavar{a}{\isasymrbrakk}\ {\isasymLongrightarrow}\ \isavar{{\isasymGamma}}\ {\isasymturnstile}\ \isavar{a}\ \isactrlbold {\isasymlongrightarrow}\ \isavar{c}}%
}%
\SNIP{Hybrids-Paper-Statements:thm:n2pr-trmNegI+2-0}{%
\isakeywordONE{thm}\isamarkupfalse%
\ n{\isadigit{2}}pr{\isacharunderscore}{\kern0pt}trmNegI%
\isanewline%
}%
\SNIP{Hybrids-Paper-Statements:thm:n2pr-trmNegI+2-1}{%
\isa{\isaconst{n{\isadigit{2}}pr}\ {\isacharparenleft}{\kern0pt}{\isasymlambda}\isabound{x}\ \isabound{y}{\isachardot}{\kern0pt}\ {\isasymlbrace}\isavar{a}\ \isabound{x}\ \isabound{y}{\isasymrbrace}{\isacharparenright}{\kern0pt}\ {\isasymLongrightarrow}\ \isaconst{n{\isadigit{2}}pr}\ {\isacharparenleft}{\kern0pt}{\isasymlambda}\isabound{x}\ \isabound{y}{\isachardot}{\kern0pt}\ {\isasymlbrace}\isactrlbold {\isasymnot}\isavar{a}\ \isabound{x}\ \isabound{y}{\isasymrbrace}{\isacharparenright}{\kern0pt}}%
}%
\SNIP{Hybrids-Paper-Statements:context:coding+1-0}{%
\isakeywordONE{context}\isamarkupfalse%
\ coding%
}%
\SNIP{Hybrids-Paper-Statements:thm:decode-encode+1-0}{%
\isakeywordONE{thm}\isamarkupfalse%
\ decode{\isacharunderscore}{\kern0pt}encode%
\isanewline%
}%
\SNIP{Hybrids-Paper-Statements:thm:decode-encode+1-1}{%
\isa{\isaconst{class{\isachardot}{\kern0pt}coding}\ \isavar{encode}\ {\isasymLongrightarrow}\ \isaconst{coding{\isachardot}{\kern0pt}decode}\ \isavar{encode}\ {\isacharparenleft}{\kern0pt}\isavar{encode}\ \isavar{x}{\isacharparenright}{\kern0pt}\ {\isacharequal}{\kern0pt}\ \isavar{x}}%
}%
\SNIP{Hybrids-Paper-Statements:thm:encode-eq+1-0}{%
\isakeywordONE{thm}\isamarkupfalse%
\ encode{\isacharunderscore}{\kern0pt}eq%
\isanewline%
}%
\SNIP{Hybrids-Paper-Statements:thm:encode-eq+1-1}{%
\isa{\isaconst{class{\isachardot}{\kern0pt}coding}\ \isavar{encode}\ {\isasymLongrightarrow}\ {\isacharparenleft}{\kern0pt}\isavar{encode}\ \isavar{x}\ {\isacharequal}{\kern0pt}\ \isavar{encode}\ \isavar{y}{\isacharparenright}{\kern0pt}\ {\isacharequal}{\kern0pt}\ {\isacharparenleft}{\kern0pt}\isavar{x}\ {\isacharequal}{\kern0pt}\ \isavar{y}{\isacharparenright}{\kern0pt}}%
}%
\SNIP{Hybrids-Paper-Statements:context:prf-derives+2-0}{%
\isakeywordONE{context}\isamarkupfalse%
\ prf{\isacharunderscore}{\kern0pt}derives%
}%
\SNIP{Hybrids-Paper-Statements:thm:entails-derivesI+1-0}{%
\isakeywordONE{thm}\isamarkupfalse%
\ entails{\isacharunderscore}{\kern0pt}derivesI%
\isanewline%
}%
\SNIP{Hybrids-Paper-Statements:thm:entails-derivesI+1-1}{%
\isa{{\isasymlbrakk}\isaconst{prf{\isacharunderscore}{\kern0pt}derives{\isachardot}{\kern0pt}valid}\ \isavar{derives}\ \isavar{P}{\isacharsemicolon}{\kern0pt}\ \isavar{derives}\ \isavar{P}\ \isavar{{\isasymGamma}}\ \isavar{c}{\isasymrbrakk}\ {\isasymLongrightarrow}\ \isaconst{prf{\isacharunderscore}{\kern0pt}derives{\isachardot}{\kern0pt}entails}\ \isavar{derives}\ \isavar{{\isasymGamma}}\ \isavar{c}}%
}%
\SNIP{Hybrids-Paper-Statements:thm:entails-provesI+1-0}{%
\isakeywordONE{thm}\isamarkupfalse%
\ entails{\isacharunderscore}{\kern0pt}provesI%
\isanewline%
}%
\SNIP{Hybrids-Paper-Statements:thm:entails-provesI+1-1}{%
\isa{\isaconst{prf{\isacharunderscore}{\kern0pt}derives{\isachardot}{\kern0pt}proves}\ \isavar{derives}\ \isavar{P}\ \isavar{{\isasymGamma}}\ \isavar{c}\ {\isasymLongrightarrow}\ \isaconst{prf{\isacharunderscore}{\kern0pt}derives{\isachardot}{\kern0pt}entails}\ \isavar{derives}\ \isavar{{\isasymGamma}}\ \isavar{c}}%
}%
\SNIP{Hybrids-Paper-Statements:context:rga-syntax+9-0}{%
\isakeywordONE{context}\isamarkupfalse%
\ rga{\isacharunderscore}{\kern0pt}syntax%
}%
\SNIP{Hybrids-Paper-Statements:thm:gmk-bs-and+1-0}{%
\isakeywordONE{thm}\isamarkupfalse%
\ gmk{\isacharunderscore}{\kern0pt}bs{\isacharunderscore}{\kern0pt}and%
\isanewline%
}%
\SNIP{Hybrids-Paper-Statements:thm:gmk-bs-and+1-1}{%
\isa{\isaconst{bsub}\ \isavar{a}\ {\isacharparenleft}{\kern0pt}\isavar{s}\ \isactrlbold {\isasymand}\ \isavar{t}{\isacharparenright}{\kern0pt}\ {\isacharequal}{\kern0pt}\ \isaconst{bsub}\ \isavar{a}\ \isavar{s}\ \isactrlbold {\isasymand}\ \isaconst{bsub}\ \isavar{a}\ \isavar{t}}%
}%
\SNIP{Hybrids-Paper-Statements:thm:gmk-bs-cmVal+1-0}{%
\isakeywordONE{thm}\isamarkupfalse%
\ gmk{\isacharunderscore}{\kern0pt}bs{\isacharunderscore}{\kern0pt}cmVal%
\isanewline%
}%
\SNIP{Hybrids-Paper-Statements:thm:gmk-bs-cmVal+1-1}{%
\isa{\isaconst{bsub}\ \isavar{a}\ {\isacharparenleft}{\kern0pt}\isaconst{rga{\isachardot}{\kern0pt}cmVal}\ \isavar{c}\ \isavar{n}{\isacharparenright}{\kern0pt}\ {\isacharequal}{\kern0pt}\ \isaconst{rga{\isachardot}{\kern0pt}cmVal}\ {\isacharparenleft}{\kern0pt}\isaconst{bsub}\ \isavar{a}\ \isavar{c}{\isacharparenright}{\kern0pt}\ {\isacharparenleft}{\kern0pt}\isaconst{bsub}\ \isavar{a}\ \isavar{n}{\isacharparenright}{\kern0pt}}%
}%
\SNIP{Hybrids-Paper-Statements:thm:gsig-wftx+1-0}{%
\isakeywordONE{thm}\isamarkupfalse%
\ gsig{\isacharunderscore}{\kern0pt}wftx%
\isanewline%
}%
\SNIP{Hybrids-Paper-Statements:thm:gsig-wftx+1-1}{%
\isa{\isaconst{gsig}\ {\isacharparenleft}{\kern0pt}\isaconst{wftx}\ \isavar{E}{\isacharparenright}{\kern0pt}\ {\isacharparenleft}{\kern0pt}\isaconst{hstepx}\ \isavar{E}{\isacharparenright}{\kern0pt}}%
}%
\SNIP{Hybrids-Paper-Statements:thm:hsx-beta+1-0}{%
\isakeywordONE{thm}\isamarkupfalse%
\ hsx{\isacharunderscore}{\kern0pt}beta%
\isanewline%
}%
\SNIP{Hybrids-Paper-Statements:thm:hsx-beta+1-1}{%
\isa{\isaconst{wftx}\ \isavar{E}\ \isavar{t}\ {\isasymLongrightarrow}\ \isaconst{hstepx}\ \isavar{E}\ {\isacharparenleft}{\kern0pt}{\isacharparenleft}{\kern0pt}\isactrlbold {\isasymlambda}\isavar{b}{\isacharparenright}{\kern0pt}\ \isactrlbold {\isasymcdot}\ \isavar{t}{\isacharparenright}{\kern0pt}\ {\isacharparenleft}{\kern0pt}\isaconst{bsub}\ \isavar{t}\ \isavar{b}{\isacharparenright}{\kern0pt}}%
}%
\SNIP{Hybrids-Paper-Statements:thm:rim-hyp-def+1-0}{%
\isakeywordONE{thm}\isamarkupfalse%
\ rim{\isacharunderscore}{\kern0pt}hyp{\isacharunderscore}{\kern0pt}def%
\isanewline%
}%
\SNIP{Hybrids-Paper-Statements:thm:rim-hyp-def+1-1}{%
\isa{\isaconst{rim{\isacharunderscore}{\kern0pt}hyp}\ \isavar{imp}\ \isavar{A}\ \isavar{{\isasymtau}}\ \isavar{{\isasymrho}}\ \isavar{x}\ \isavar{x{\isacharprime}{\kern0pt}}\ \isavar{w}\ {\isasymequiv}\ if\ \isaconst{gmk{\isacharunderscore}{\kern0pt}pos}\ \isavar{A}\ then\ \isaconst{gmk{\isacharunderscore}{\kern0pt}mat}\ \isavar{A}\ \isavar{{\isasymtau}}\ \isavar{{\isasymrho}}\ \isavar{x}\ \isavar{x{\isacharprime}{\kern0pt}}\ \isavar{w}\ else\ \isaconst{rim{\isacharunderscore}{\kern0pt}per}\ \isavar{imp}\ \isavar{A}\ \isavar{{\isasymtau}}\ \isavar{{\isasymrho}}\ \isavar{x}\ \isavar{x{\isacharprime}{\kern0pt}}}%
}%
\SNIP{Hybrids-Paper-Statements:thm:rim-hyp-subf+1-0}{%
\isakeywordONE{thm}\isamarkupfalse%
\ rim{\isacharunderscore}{\kern0pt}hyp{\isacharunderscore}{\kern0pt}subf%
\isanewline%
}%
\SNIP{Hybrids-Paper-Statements:thm:rim-hyp-subf+1-1}{%
\isa{\isaconst{rim{\isacharunderscore}{\kern0pt}impS}\ \isavar{imp}\ {\isasymLongrightarrow}\ \isavar{g}\ {\isasymdownharpoonleft}\ \isaconst{rim{\isacharunderscore}{\kern0pt}hyp}\ \isavar{imp}\ \isavar{X}\ \isavar{{\isasymtau}}\ \isavar{{\isasymrho}}\ \isavar{x}\ \isavar{x{\isacharprime}{\kern0pt}}\ \isavar{w}\ {\isacharequal}{\kern0pt}\ \isaconst{rim{\isacharunderscore}{\kern0pt}hyp}\ \isavar{imp}\ \isavar{X}\ \isavar{{\isasymtau}}\ {\isacharparenleft}{\kern0pt}\isaconst{map}\ {\isacharparenleft}{\kern0pt}{\isacharparenleft}{\kern0pt}{\isasymdownharpoonleft}{\isacharparenright}{\kern0pt}\ \isavar{g}{\isacharparenright}{\kern0pt}\ \isavar{{\isasymrho}}{\isacharparenright}{\kern0pt}\ {\isacharparenleft}{\kern0pt}\isavar{g}\ {\isasymdownharpoonleft}\ \isavar{x}{\isacharparenright}{\kern0pt}\ {\isacharparenleft}{\kern0pt}\isavar{g}\ {\isasymdownharpoonleft}\ \isavar{x{\isacharprime}{\kern0pt}}{\isacharparenright}{\kern0pt}\ {\isacharparenleft}{\kern0pt}\isavar{g}\ {\isasymdownharpoonleft}\ \isavar{w}{\isacharparenright}{\kern0pt}}%
}%
\SNIP{Hybrids-Paper-Statements:context:sri-sound+6-0}{%
\isakeywordONE{context}\isamarkupfalse%
\ sri{\isacharunderscore}{\kern0pt}sound%
}%
\SNIP{Hybrids-Paper-Statements:thm:grk-cfix-F-not-derivable+1-0}{%
\isakeywordONE{thm}\isamarkupfalse%
\ grk{\isacharunderscore}{\kern0pt}cfix{\isacharunderscore}{\kern0pt}F{\isacharunderscore}{\kern0pt}not{\isacharunderscore}{\kern0pt}derivable%
\isanewline%
}%
\SNIP{Hybrids-Paper-Statements:thm:grk-cfix-F-not-derivable+1-1}{%
\isa{{\isasymlbrakk}\isaconst{sri{\isacharunderscore}{\kern0pt}sound}\ \isavar{slt}\ \isavar{sR}\ \isavar{E}\ \isavar{ar}\ \isavar{lv}\ \isavar{ante}\ \isavar{X}{\isacharsemicolon}{\kern0pt}\ \isavar{k}\ {\isasymin}\ \isavar{E}{\isacharsemicolon}{\kern0pt}\ {\isadigit{0}}\ {\isacharless}{\kern0pt}\ \isavar{ar}\ \isavar{k}{\isasymrbrakk}\ {\isasymLongrightarrow}\ {\isasymnot}\ \isaconst{prf{\isacharunderscore}{\kern0pt}derives{\isachardot}{\kern0pt}entails}\ {\isacharparenleft}{\kern0pt}\isaconst{sri{\isacharunderscore}{\kern0pt}host{\isachardot}{\kern0pt}sri{\isacharunderscore}{\kern0pt}derives}\ \isavar{E}\ \isavar{ar}\ \isavar{ante}\ \isavar{X}\ {\isacharparenleft}{\kern0pt}{\isasymlambda}{\isacharunderscore}{\kern0pt}\ {\isacharunderscore}{\kern0pt}{\isachardot}{\kern0pt}\ {\isacharbrackleft}{\kern0pt}{\isacharbrackright}{\kern0pt}{\isacharparenright}{\kern0pt}{\isacharparenright}{\kern0pt}\ {\isasymemptyset}\ {\isacharparenleft}{\kern0pt}\isaconst{sri{\isacharunderscore}{\kern0pt}F}\ \isavar{k}\ {\isacharparenleft}{\kern0pt}\isaconst{replicate}\ {\isacharparenleft}{\kern0pt}\isavar{ar}\ \isavar{k}{\isacharparenright}{\kern0pt}\ {\isacharparenleft}{\kern0pt}\isaconst{sri{\isacharunderscore}{\kern0pt}host{\isachardot}{\kern0pt}grk{\isacharunderscore}{\kern0pt}cfix}\ \isavar{ar}\ \isavar{k}{\isacharparenright}{\kern0pt}{\isacharparenright}{\kern0pt}\ \isavar{b}{\isacharparenright}{\kern0pt}}%
}%
\SNIP{Hybrids-Paper-Statements:thm:grk-rk-exq-wit+1-0}{%
\isakeywordONE{thm}\isamarkupfalse%
\ grk{\isacharunderscore}{\kern0pt}rk{\isacharunderscore}{\kern0pt}exq{\isacharunderscore}{\kern0pt}wit%
\isanewline%
}%
\SNIP{Hybrids-Paper-Statements:thm:grk-rk-exq-wit+1-1}{%
\isa{{\isasymlbrakk}\isaconst{sri{\isacharunderscore}{\kern0pt}sound}\ \isavar{slt}\ \isavar{sR}\ \isavar{E}\ \isavar{ar}\ \isavar{lv}\ \isavar{ante}\ \isavar{X}{\isacharsemicolon}{\kern0pt}\ \isaconst{prf{\isacharunderscore}{\kern0pt}derives{\isachardot}{\kern0pt}entails}\ {\isacharparenleft}{\kern0pt}\isaconst{sri{\isacharunderscore}{\kern0pt}host{\isachardot}{\kern0pt}sri{\isacharunderscore}{\kern0pt}derives}\ \isavar{E}\ \isavar{ar}\ \isavar{ante}\ \isavar{X}\ {\isacharparenleft}{\kern0pt}{\isasymlambda}{\isacharunderscore}{\kern0pt}\ {\isacharunderscore}{\kern0pt}{\isachardot}{\kern0pt}\ {\isacharbrackleft}{\kern0pt}{\isacharbrackright}{\kern0pt}{\isacharparenright}{\kern0pt}{\isacharparenright}{\kern0pt}\ {\isasymemptyset}\ {\isacharparenleft}{\kern0pt}\isaconst{exq}\ \isavar{D}{\isacharparenright}{\kern0pt}{\isasymrbrakk}\ {\isasymLongrightarrow}\ {\isasymexists}\isabound{n}{\isachardot}{\kern0pt}\ \isaconst{prf{\isacharunderscore}{\kern0pt}derives{\isachardot}{\kern0pt}entails}\ {\isacharparenleft}{\kern0pt}\isaconst{sri{\isacharunderscore}{\kern0pt}host{\isachardot}{\kern0pt}sri{\isacharunderscore}{\kern0pt}derives}\ \isavar{E}\ \isavar{ar}\ \isavar{ante}\ \isavar{X}\ {\isacharparenleft}{\kern0pt}{\isasymlambda}{\isacharunderscore}{\kern0pt}\ {\isacharunderscore}{\kern0pt}{\isachardot}{\kern0pt}\ {\isacharbrackleft}{\kern0pt}{\isacharbrackright}{\kern0pt}{\isacharparenright}{\kern0pt}{\isacharparenright}{\kern0pt}\ {\isasymemptyset}\ {\isacharparenleft}{\kern0pt}\isaconst{bsub}\ {\isacharparenleft}{\kern0pt}\isactrlbold n\isabound{n}{\isacharparenright}{\kern0pt}\ \isavar{D}{\isacharparenright}{\kern0pt}}%
}%
\SNIP{Hybrids-Paper-Statements:thm:grk-rk-num-eq+1-0}{%
\isakeywordONE{thm}\isamarkupfalse%
\ grk{\isacharunderscore}{\kern0pt}rk{\isacharunderscore}{\kern0pt}num{\isacharunderscore}{\kern0pt}eq%
\isanewline%
}%
\SNIP{Hybrids-Paper-Statements:thm:grk-rk-num-eq+1-1}{%
\isa{{\isasymlbrakk}\isaconst{sri{\isacharunderscore}{\kern0pt}sound}\ \isavar{slt}\ \isavar{sR}\ \isavar{E}\ \isavar{ar}\ \isavar{lv}\ \isavar{ante}\ \isavar{X}{\isacharsemicolon}{\kern0pt}\ \isaconst{prf{\isacharunderscore}{\kern0pt}derives{\isachardot}{\kern0pt}entails}\ {\isacharparenleft}{\kern0pt}\isaconst{sri{\isacharunderscore}{\kern0pt}host{\isachardot}{\kern0pt}sri{\isacharunderscore}{\kern0pt}derives}\ \isavar{E}\ \isavar{ar}\ \isavar{ante}\ \isavar{X}\ {\isacharparenleft}{\kern0pt}{\isasymlambda}{\isacharunderscore}{\kern0pt}\ {\isacharunderscore}{\kern0pt}{\isachardot}{\kern0pt}\ {\isacharbrackleft}{\kern0pt}{\isacharbrackright}{\kern0pt}{\isacharparenright}{\kern0pt}{\isacharparenright}{\kern0pt}\ {\isasymemptyset}\ {\isacharparenleft}{\kern0pt}\isactrlbold n\isavar{a}\ \isactrlbold {\isacharequal}{\kern0pt}\ \isactrlbold n\isavar{b}{\isacharparenright}{\kern0pt}{\isasymrbrakk}\ {\isasymLongrightarrow}\ \isavar{a}\ {\isacharequal}{\kern0pt}\ \isavar{b}}%
}%
\SNIP{Hybrids-Paper-Statements:thm:sri-cert-only+1-0}{%
\isakeywordONE{thm}\isamarkupfalse%
\ sri{\isacharunderscore}{\kern0pt}cert{\isacharunderscore}{\kern0pt}only%
\isanewline%
}%
\SNIP{Hybrids-Paper-Statements:thm:sri-cert-only+1-1}{%
\isa{\isaconst{sri{\isacharunderscore}{\kern0pt}sound}\ \isavar{slt}\ \isavar{sR}\ \isavar{E}\ \isavar{ar}\ \isavar{lv}\ \isavar{ante}\ \isavar{X}\ {\isasymLongrightarrow}\ \isaconst{sri{\isacharunderscore}{\kern0pt}host{\isachardot}{\kern0pt}rko}\ \isavar{E}\ \isavar{ar}\ \isavar{lv}\ \isavar{ante}\ \isavar{X}\ {\isacharparenleft}{\kern0pt}{\isasymlambda}{\isacharunderscore}{\kern0pt}\ {\isacharunderscore}{\kern0pt}{\isachardot}{\kern0pt}\ {\isacharbrackleft}{\kern0pt}{\isacharbrackright}{\kern0pt}{\isacharparenright}{\kern0pt}\ {\isacharparenleft}{\kern0pt}\isaconst{sri{\isacharunderscore}{\kern0pt}host{\isachardot}{\kern0pt}sri{\isacharunderscore}{\kern0pt}L}\ \isavar{slt}\ \isavar{E}\ \isavar{ar}\ \isavar{lv}\ \isavar{ante}\ \isavar{X}\ {\isacharparenleft}{\kern0pt}{\isasymlambda}{\isacharunderscore}{\kern0pt}\ {\isacharunderscore}{\kern0pt}{\isachardot}{\kern0pt}\ {\isacharbrackleft}{\kern0pt}{\isacharbrackright}{\kern0pt}{\isacharparenright}{\kern0pt}{\isacharparenright}{\kern0pt}\ {\isacharparenleft}{\kern0pt}{\isasymlambda}{\isacharunderscore}{\kern0pt}{\isachardot}{\kern0pt}\ \isaconst{True}{\isacharparenright}{\kern0pt}\ \isavar{s}\ \isavar{t}\ \isavar{r}\ {\isacharequal}{\kern0pt}\ \isaconst{sri{\isacharunderscore}{\kern0pt}tab{\isachardot}{\kern0pt}rkoc}\ \isavar{E}\ \isavar{ar}\ \isavar{ante}\ {\isacharparenleft}{\kern0pt}\isaconst{prf{\isacharunderscore}{\kern0pt}derives{\isachardot}{\kern0pt}proves}\ {\isacharparenleft}{\kern0pt}\isaconst{sri{\isacharunderscore}{\kern0pt}host{\isachardot}{\kern0pt}sri{\isacharunderscore}{\kern0pt}derives}\ \isavar{E}\ \isavar{ar}\ \isavar{ante}\ \isavar{X}\ {\isacharparenleft}{\kern0pt}{\isasymlambda}{\isacharunderscore}{\kern0pt}\ {\isacharunderscore}{\kern0pt}{\isachardot}{\kern0pt}\ {\isacharbrackleft}{\kern0pt}{\isacharbrackright}{\kern0pt}{\isacharparenright}{\kern0pt}{\isacharparenright}{\kern0pt}{\isacharparenright}{\kern0pt}\ \isavar{s}\ \isavar{t}\ \isavar{r}}%
}%
\SNIP{Hybrids-Paper-Statements:thm:sri-cfix-F-not-derivable+1-0}{%
\isakeywordONE{thm}\isamarkupfalse%
\ sri{\isacharunderscore}{\kern0pt}cfix{\isacharunderscore}{\kern0pt}F{\isacharunderscore}{\kern0pt}not{\isacharunderscore}{\kern0pt}derivable%
\isanewline%
}%
\SNIP{Hybrids-Paper-Statements:thm:sri-cfix-F-not-derivable+1-1}{%
\isa{{\isasymlbrakk}\isaconst{sri{\isacharunderscore}{\kern0pt}sound}\ \isavar{slt}\ \isavar{sR}\ \isavar{E}\ \isavar{ar}\ \isavar{lv}\ \isavar{ante}\ \isavar{X}{\isacharsemicolon}{\kern0pt}\ \isavar{k}\ {\isasymin}\ \isavar{E}{\isacharsemicolon}{\kern0pt}\ \isavar{ar}\ \isavar{k}\ {\isacharequal}{\kern0pt}\ {\isadigit{1}}{\isasymrbrakk}\ {\isasymLongrightarrow}\ {\isasymnot}\ \isaconst{prf{\isacharunderscore}{\kern0pt}derives{\isachardot}{\kern0pt}entails}\ {\isacharparenleft}{\kern0pt}\isaconst{sri{\isacharunderscore}{\kern0pt}host{\isachardot}{\kern0pt}sri{\isacharunderscore}{\kern0pt}derives}\ \isavar{E}\ \isavar{ar}\ \isavar{ante}\ \isavar{X}\ {\isacharparenleft}{\kern0pt}{\isasymlambda}{\isacharunderscore}{\kern0pt}\ {\isacharunderscore}{\kern0pt}{\isachardot}{\kern0pt}\ {\isacharbrackleft}{\kern0pt}{\isacharbrackright}{\kern0pt}{\isacharparenright}{\kern0pt}{\isacharparenright}{\kern0pt}\ {\isasymemptyset}\ {\isacharparenleft}{\kern0pt}\isaconst{sri{\isacharunderscore}{\kern0pt}F}\ \isavar{k}\ {\isacharbrackleft}{\kern0pt}\isaconst{sri{\isacharunderscore}{\kern0pt}cfix}\ \isavar{k}{\isacharbrackright}{\kern0pt}\ \isavar{b}{\isacharparenright}{\kern0pt}}%
}%
\SNIP{Hybrids-Paper-Statements:thm:sri-cfix-independent+1-0}{%
\isakeywordONE{thm}\isamarkupfalse%
\ sri{\isacharunderscore}{\kern0pt}cfix{\isacharunderscore}{\kern0pt}independent%
\isanewline%
}%
\SNIP{Hybrids-Paper-Statements:thm:sri-cfix-independent+1-1}{%
\isa{{\isasymlbrakk}\isaconst{sri{\isacharunderscore}{\kern0pt}sound}\ \isavar{slt}\ \isavar{sR}\ \isavar{E}\ \isavar{ar}\ \isavar{lv}\ \isavar{ante}\ \isavar{X}{\isacharsemicolon}{\kern0pt}\ \isavar{k}\ {\isasymin}\ \isavar{E}{\isacharsemicolon}{\kern0pt}\ \isavar{ar}\ \isavar{k}\ {\isacharequal}{\kern0pt}\ {\isadigit{1}}{\isasymrbrakk}\ {\isasymLongrightarrow}\ {\isasymnot}\ \isaconst{prf{\isacharunderscore}{\kern0pt}derives{\isachardot}{\kern0pt}entails}\ {\isacharparenleft}{\kern0pt}\isaconst{sri{\isacharunderscore}{\kern0pt}host{\isachardot}{\kern0pt}sri{\isacharunderscore}{\kern0pt}derives}\ \isavar{E}\ \isavar{ar}\ \isavar{ante}\ \isavar{X}\ {\isacharparenleft}{\kern0pt}{\isasymlambda}{\isacharunderscore}{\kern0pt}\ {\isacharunderscore}{\kern0pt}{\isachardot}{\kern0pt}\ {\isacharbrackleft}{\kern0pt}{\isacharbrackright}{\kern0pt}{\isacharparenright}{\kern0pt}{\isacharparenright}{\kern0pt}\ {\isasymemptyset}\ {\isacharparenleft}{\kern0pt}\isaconst{sri{\isacharunderscore}{\kern0pt}cfix}\ \isavar{k}{\isacharparenright}{\kern0pt}\isasep\isanewline%
}%
\SNIP{Hybrids-Paper-Statements:thm:sri-cfix-independent+1-2}{%
{\isasymlbrakk}\isaconst{sri{\isacharunderscore}{\kern0pt}sound}\ \isavar{slt}\ \isavar{sR}\ \isavar{E}\ \isavar{ar}\ \isavar{lv}\ \isavar{ante}\ \isavar{X}{\isacharsemicolon}{\kern0pt}\ \isavar{k}\ {\isasymin}\ \isavar{E}{\isacharsemicolon}{\kern0pt}\ \isavar{ar}\ \isavar{k}\ {\isacharequal}{\kern0pt}\ {\isadigit{1}}{\isasymrbrakk}\ {\isasymLongrightarrow}\ {\isasymnot}\ \isaconst{prf{\isacharunderscore}{\kern0pt}derives{\isachardot}{\kern0pt}entails}\ {\isacharparenleft}{\kern0pt}\isaconst{sri{\isacharunderscore}{\kern0pt}host{\isachardot}{\kern0pt}sri{\isacharunderscore}{\kern0pt}derives}\ \isavar{E}\ \isavar{ar}\ \isavar{ante}\ \isavar{X}\ {\isacharparenleft}{\kern0pt}{\isasymlambda}{\isacharunderscore}{\kern0pt}\ {\isacharunderscore}{\kern0pt}{\isachardot}{\kern0pt}\ {\isacharbrackleft}{\kern0pt}{\isacharbrackright}{\kern0pt}{\isacharparenright}{\kern0pt}{\isacharparenright}{\kern0pt}\ {\isasymemptyset}\ {\isacharparenleft}{\kern0pt}\isactrlbold {\isasymnot}\isaconst{sri{\isacharunderscore}{\kern0pt}cfix}\ \isavar{k}{\isacharparenright}{\kern0pt}}%
}%
\SNIP{Hybrids-Paper-Statements:thm:sri-num-vals+1-0}{%
\isakeywordONE{thm}\isamarkupfalse%
\ sri{\isacharunderscore}{\kern0pt}num{\isacharunderscore}{\kern0pt}vals%
\isanewline%
}%
\SNIP{Hybrids-Paper-Statements:thm:sri-num-vals+1-1}{%
\isa{{\isasymlbrakk}\isaconst{sri{\isacharunderscore}{\kern0pt}sound}\ \isavar{slt}\ \isavar{sR}\ \isavar{E}\ \isavar{ar}\ \isavar{lv}\ \isavar{ante}\ \isavar{X}{\isacharsemicolon}{\kern0pt}\ \isaconst{list{\isacharunderscore}{\kern0pt}all{\isadigit{2}}}\ {\isacharparenleft}{\kern0pt}{\isasymlambda}\isabound{t}\ \isabound{n}{\isachardot}{\kern0pt}\ {\isasymexists}\isabound{s}{\isachardot}{\kern0pt}\ \isaconst{sri{\isacharunderscore}{\kern0pt}host{\isachardot}{\kern0pt}rko}\ \isavar{E}\ \isavar{ar}\ \isavar{lv}\ \isavar{ante}\ \isavar{X}\ {\isacharparenleft}{\kern0pt}{\isasymlambda}{\isacharunderscore}{\kern0pt}\ {\isacharunderscore}{\kern0pt}{\isachardot}{\kern0pt}\ {\isacharbrackleft}{\kern0pt}{\isacharbrackright}{\kern0pt}{\isacharparenright}{\kern0pt}\ {\isacharparenleft}{\kern0pt}\isaconst{sri{\isacharunderscore}{\kern0pt}host{\isachardot}{\kern0pt}sri{\isacharunderscore}{\kern0pt}L}\ \isavar{slt}\ \isavar{E}\ \isavar{ar}\ \isavar{lv}\ \isavar{ante}\ \isavar{X}\ {\isacharparenleft}{\kern0pt}{\isasymlambda}{\isacharunderscore}{\kern0pt}\ {\isacharunderscore}{\kern0pt}{\isachardot}{\kern0pt}\ {\isacharbrackleft}{\kern0pt}{\isacharbrackright}{\kern0pt}{\isacharparenright}{\kern0pt}{\isacharparenright}{\kern0pt}\ {\isacharparenleft}{\kern0pt}{\isasymlambda}{\isacharunderscore}{\kern0pt}{\isachardot}{\kern0pt}\ \isaconst{True}{\isacharparenright}{\kern0pt}\ \isabound{s}\ \isabound{t}\ \isabound{n}{\isacharparenright}{\kern0pt}\ {\isacharparenleft}{\kern0pt}\isaconst{map}\ \isaconst{trm{\isacharunderscore}{\kern0pt}num}\ \isavar{ns}{\isacharparenright}{\kern0pt}\ \isavar{ns{\isacharprime}{\kern0pt}}{\isasymrbrakk}\ {\isasymLongrightarrow}\ \isavar{ns{\isacharprime}{\kern0pt}}\ {\isacharequal}{\kern0pt}\ \isavar{ns}}%
}%
\SNIP{Hybrids-Paper-Statements:thm:sri-provable-true+1-0}{%
\isakeywordONE{thm}\isamarkupfalse%
\ sri{\isacharunderscore}{\kern0pt}provable{\isacharunderscore}{\kern0pt}true%
\isanewline%
}%
\SNIP{Hybrids-Paper-Statements:thm:sri-provable-true+1-1}{%
\isa{{\isasymlbrakk}\isaconst{sri{\isacharunderscore}{\kern0pt}sound}\ \isavar{slt}\ \isavar{sR}\ \isavar{E}\ \isavar{ar}\ \isavar{lv}\ \isavar{ante}\ \isavar{X}{\isacharsemicolon}{\kern0pt}\ \isaconst{prf{\isacharunderscore}{\kern0pt}derives{\isachardot}{\kern0pt}entails}\ {\isacharparenleft}{\kern0pt}\isaconst{sri{\isacharunderscore}{\kern0pt}host{\isachardot}{\kern0pt}sri{\isacharunderscore}{\kern0pt}derives}\ \isavar{E}\ \isavar{ar}\ \isavar{ante}\ \isavar{X}\ {\isacharparenleft}{\kern0pt}{\isasymlambda}{\isacharunderscore}{\kern0pt}\ {\isacharunderscore}{\kern0pt}{\isachardot}{\kern0pt}\ {\isacharbrackleft}{\kern0pt}{\isacharbrackright}{\kern0pt}{\isacharparenright}{\kern0pt}{\isacharparenright}{\kern0pt}\ {\isasymemptyset}\ \isavar{c}{\isasymrbrakk}\ {\isasymLongrightarrow}\ {\isasymexists}\isabound{s}{\isachardot}{\kern0pt}\ \isaconst{sri{\isacharunderscore}{\kern0pt}host{\isachardot}{\kern0pt}rko}\ \isavar{E}\ \isavar{ar}\ \isavar{lv}\ \isavar{ante}\ \isavar{X}\ {\isacharparenleft}{\kern0pt}{\isasymlambda}{\isacharunderscore}{\kern0pt}\ {\isacharunderscore}{\kern0pt}{\isachardot}{\kern0pt}\ {\isacharbrackleft}{\kern0pt}{\isacharbrackright}{\kern0pt}{\isacharparenright}{\kern0pt}\ {\isacharparenleft}{\kern0pt}\isaconst{sri{\isacharunderscore}{\kern0pt}host{\isachardot}{\kern0pt}sri{\isacharunderscore}{\kern0pt}L}\ \isavar{slt}\ \isavar{E}\ \isavar{ar}\ \isavar{lv}\ \isavar{ante}\ \isavar{X}\ {\isacharparenleft}{\kern0pt}{\isasymlambda}{\isacharunderscore}{\kern0pt}\ {\isacharunderscore}{\kern0pt}{\isachardot}{\kern0pt}\ {\isacharbrackleft}{\kern0pt}{\isacharbrackright}{\kern0pt}{\isacharparenright}{\kern0pt}{\isacharparenright}{\kern0pt}\ {\isacharparenleft}{\kern0pt}{\isasymlambda}{\isacharunderscore}{\kern0pt}{\isachardot}{\kern0pt}\ \isaconst{True}{\isacharparenright}{\kern0pt}\ \isabound{s}\ \isavar{c}\ {\isasymlbrace}\isaconst{True}{\isasymrbrace}}%
}%
\SNIP{Hybrids-Paper-Statements:thm:grk-cfix-not-N+1-0}{%
\isakeywordONE{thm}\isamarkupfalse%
\ grk{\isacharunderscore}{\kern0pt}cfix{\isacharunderscore}{\kern0pt}not{\isacharunderscore}{\kern0pt}N%
\isanewline%
}%
\SNIP{Hybrids-Paper-Statements:thm:grk-cfix-not-N+1-1}{%
\isa{{\isasymlbrakk}\isaconst{sri{\isacharunderscore}{\kern0pt}sound}\ \isavar{slt}\ \isavar{sR}\ \isavar{E}\ \isavar{ar}\ \isavar{lv}\ \isavar{ante}\ \isavar{X}{\isacharsemicolon}{\kern0pt}\ \isavar{k}\ {\isasymin}\ \isavar{E}{\isacharsemicolon}{\kern0pt}\ {\isadigit{0}}\ {\isacharless}{\kern0pt}\ \isavar{ar}\ \isavar{k}{\isasymrbrakk}\ {\isasymLongrightarrow}\ {\isasymnot}\ \isaconst{prf{\isacharunderscore}{\kern0pt}derives{\isachardot}{\kern0pt}entails}\ {\isacharparenleft}{\kern0pt}\isaconst{sri{\isacharunderscore}{\kern0pt}host{\isachardot}{\kern0pt}sri{\isacharunderscore}{\kern0pt}derives}\ \isavar{E}\ \isavar{ar}\ \isavar{ante}\ \isavar{X}\ {\isacharparenleft}{\kern0pt}{\isasymlambda}{\isacharunderscore}{\kern0pt}\ {\isacharunderscore}{\kern0pt}{\isachardot}{\kern0pt}\ {\isacharbrackleft}{\kern0pt}{\isacharbrackright}{\kern0pt}{\isacharparenright}{\kern0pt}{\isacharparenright}{\kern0pt}\ {\isasymemptyset}\ {\isacharparenleft}{\kern0pt}\isaconst{sri{\isacharunderscore}{\kern0pt}host{\isachardot}{\kern0pt}grk{\isacharunderscore}{\kern0pt}cfix}\ \isavar{ar}\ \isavar{k}\ \isactrlbold N{\isacharparenright}{\kern0pt}}%
}%
\SNIP{Hybrids-Paper-Statements:thm:sgm-halting-undecided-re+1-0}{%
\isakeywordONE{thm}\isamarkupfalse%
\ sgm{\isacharunderscore}{\kern0pt}halting{\isacharunderscore}{\kern0pt}undecided{\isacharunderscore}{\kern0pt}re%
\isanewline%
}%
\SNIP{Hybrids-Paper-Statements:thm:sgm-halting-undecided-re+1-1}{%
\isa{{\isasymlbrakk}\isaconst{sri{\isacharunderscore}{\kern0pt}sound}\ \isavar{slt}\ \isavar{sR}\ \isavar{E}\ \isavar{ar}\ \isavar{lv}\ \isavar{ante}\ \isavar{X}{\isacharsemicolon}{\kern0pt}\ \isaconst{renp}\ {\isacharparenleft}{\kern0pt}{\isasymlambda}\isabound{x}{\isachardot}{\kern0pt}\ \isaconst{prf{\isacharunderscore}{\kern0pt}derives{\isachardot}{\kern0pt}entails}\ {\isacharparenleft}{\kern0pt}\isaconst{sri{\isacharunderscore}{\kern0pt}host{\isachardot}{\kern0pt}sri{\isacharunderscore}{\kern0pt}derives}\ \isavar{E}\ \isavar{ar}\ \isavar{ante}\ \isavar{X}\ {\isacharparenleft}{\kern0pt}{\isasymlambda}{\isacharunderscore}{\kern0pt}\ {\isacharunderscore}{\kern0pt}{\isachardot}{\kern0pt}\ {\isacharbrackleft}{\kern0pt}{\isacharbrackright}{\kern0pt}{\isacharparenright}{\kern0pt}{\isacharparenright}{\kern0pt}\ {\isasymemptyset}\ {\isacharparenleft}{\kern0pt}\isaconst{ouniv}\ \isabound{x}{\isacharparenright}{\kern0pt}{\isacharparenright}{\kern0pt}{\isasymrbrakk}\ {\isasymLongrightarrow}\ {\isasymexists}\isabound{x}{\isachardot}{\kern0pt}\ \isabound{x}\ {\isasymin}\ {\isacharminus}{\kern0pt}\ \isaconst{diagK}\ {\isasymand}\ {\isasymnot}\ \isaconst{prf{\isacharunderscore}{\kern0pt}derives{\isachardot}{\kern0pt}entails}\ {\isacharparenleft}{\kern0pt}\isaconst{sri{\isacharunderscore}{\kern0pt}host{\isachardot}{\kern0pt}sri{\isacharunderscore}{\kern0pt}derives}\ \isavar{E}\ \isavar{ar}\ \isavar{ante}\ \isavar{X}\ {\isacharparenleft}{\kern0pt}{\isasymlambda}{\isacharunderscore}{\kern0pt}\ {\isacharunderscore}{\kern0pt}{\isachardot}{\kern0pt}\ {\isacharbrackleft}{\kern0pt}{\isacharbrackright}{\kern0pt}{\isacharparenright}{\kern0pt}{\isacharparenright}{\kern0pt}\ {\isasymemptyset}\ {\isacharparenleft}{\kern0pt}\isactrlbold A\ \isactrlbold {\isasymcdot}\ \isaconst{ofam}\ \isabound{x}{\isacharparenright}{\kern0pt}\ {\isasymand}\ {\isasymnot}\ \isaconst{prf{\isacharunderscore}{\kern0pt}derives{\isachardot}{\kern0pt}entails}\ {\isacharparenleft}{\kern0pt}\isaconst{sri{\isacharunderscore}{\kern0pt}host{\isachardot}{\kern0pt}sri{\isacharunderscore}{\kern0pt}derives}\ \isavar{E}\ \isavar{ar}\ \isavar{ante}\ \isavar{X}\ {\isacharparenleft}{\kern0pt}{\isasymlambda}{\isacharunderscore}{\kern0pt}\ {\isacharunderscore}{\kern0pt}{\isachardot}{\kern0pt}\ {\isacharbrackleft}{\kern0pt}{\isacharbrackright}{\kern0pt}{\isacharparenright}{\kern0pt}{\isacharparenright}{\kern0pt}\ {\isasymemptyset}\ {\isacharparenleft}{\kern0pt}\isactrlbold {\isasymnot}\isactrlbold A\ \isactrlbold {\isasymcdot}\ \isaconst{ofam}\ \isabound{x}{\isacharparenright}{\kern0pt}}%
}%
\SNIP{Hybrids-Paper-Statements:context:grk-cod+1-0}{%
\isakeywordONE{context}\isamarkupfalse%
\ grk{\isacharunderscore}{\kern0pt}cod%
}%
\SNIP{Hybrids-Paper-Statements:thm:grk-gsig-rk-ok+1-0}{%
\isakeywordONE{thm}\isamarkupfalse%
\ grk{\isacharunderscore}{\kern0pt}gsig{\isacharunderscore}{\kern0pt}rk{\isacharunderscore}{\kern0pt}ok%
\isanewline%
}%
\SNIP{Hybrids-Paper-Statements:thm:grk-gsig-rk-ok+1-1}{%
\isa{\isaconst{grk{\isacharunderscore}{\kern0pt}cod}\ \isavar{E}\ {\isasymLongrightarrow}\ \isaconst{gsig}\ {\isacharparenleft}{\kern0pt}\isaconst{sri{\isacharunderscore}{\kern0pt}ok}\ \isavar{E}\ \isavar{P}{\isacharparenright}{\kern0pt}\ \isaconst{hstep}}%
}%
\SNIP{Hybrids-Paper-Statements:thm:grk-ok-bsub+1-0}{%
\isakeywordONE{thm}\isamarkupfalse%
\ grk{\isacharunderscore}{\kern0pt}ok{\isacharunderscore}{\kern0pt}bsub%
\isanewline%
}%
\SNIP{Hybrids-Paper-Statements:thm:grk-ok-bsub+1-1}{%
\isa{{\isasymlbrakk}\isaconst{grk{\isacharunderscore}{\kern0pt}cod}\ \isavar{E}{\isacharsemicolon}{\kern0pt}\ \isaconst{sri{\isacharunderscore}{\kern0pt}ok}\ \isavar{E}\ \isavar{P}\ \isavar{b}{\isacharsemicolon}{\kern0pt}\ \isaconst{sri{\isacharunderscore}{\kern0pt}ok}\ \isavar{E}\ \isavar{P}\ \isavar{u}{\isasymrbrakk}\ {\isasymLongrightarrow}\ \isaconst{sri{\isacharunderscore}{\kern0pt}ok}\ \isavar{E}\ \isavar{P}\ {\isacharparenleft}{\kern0pt}\isaconst{bsub}\ \isavar{u}\ \isavar{b}{\isacharparenright}{\kern0pt}}%
}%
\SNIP{Hybrids-Paper-Statements:thm:grk-ok-hstep+1-0}{%
\isakeywordONE{thm}\isamarkupfalse%
\ grk{\isacharunderscore}{\kern0pt}ok{\isacharunderscore}{\kern0pt}hstep%
\isanewline%
}%
\SNIP{Hybrids-Paper-Statements:thm:grk-ok-hstep+1-1}{%
\isa{{\isasymlbrakk}\isaconst{grk{\isacharunderscore}{\kern0pt}cod}\ \isavar{E}{\isacharsemicolon}{\kern0pt}\ \isaconst{hstep}\ \isavar{c}\ \isavar{c{\isacharprime}{\kern0pt}}{\isacharsemicolon}{\kern0pt}\ \isaconst{sri{\isacharunderscore}{\kern0pt}ok}\ \isavar{E}\ \isavar{P}\ \isavar{c}{\isasymrbrakk}\ {\isasymLongrightarrow}\ \isaconst{sri{\isacharunderscore}{\kern0pt}ok}\ \isavar{E}\ \isavar{P}\ \isavar{c{\isacharprime}{\kern0pt}}}%
}%
\SNIP{Hybrids-Paper-Statements:thm:grk-ok-hstep-rev+1-0}{%
\isakeywordONE{thm}\isamarkupfalse%
\ grk{\isacharunderscore}{\kern0pt}ok{\isacharunderscore}{\kern0pt}hstep{\isacharunderscore}{\kern0pt}rev%
\isanewline%
}%
\SNIP{Hybrids-Paper-Statements:thm:grk-ok-hstep-rev+1-1}{%
\isa{{\isasymlbrakk}\isaconst{grk{\isacharunderscore}{\kern0pt}cod}\ \isavar{E}{\isacharsemicolon}{\kern0pt}\ \isaconst{hstep}\ \isavar{c}\ \isavar{c{\isacharprime}{\kern0pt}}{\isacharsemicolon}{\kern0pt}\ \isaconst{sri{\isacharunderscore}{\kern0pt}ok}\ \isavar{E}\ \isavar{P}\ \isavar{c{\isacharprime}{\kern0pt}}{\isasymrbrakk}\ {\isasymLongrightarrow}\ \isaconst{sri{\isacharunderscore}{\kern0pt}ok}\ \isavar{E}\ \isavar{P}\ \isavar{c}}%
}%
\SNIP{Hybrids-Paper-Statements:thm:grk-ok-subf+1-0}{%
\isakeywordONE{thm}\isamarkupfalse%
\ grk{\isacharunderscore}{\kern0pt}ok{\isacharunderscore}{\kern0pt}subf%
\isanewline%
}%
\SNIP{Hybrids-Paper-Statements:thm:grk-ok-subf+1-1}{%
\isa{{\isasymlbrakk}\isaconst{grk{\isacharunderscore}{\kern0pt}cod}\ \isavar{E}{\isacharsemicolon}{\kern0pt}\ \isaconst{sri{\isacharunderscore}{\kern0pt}ok}\ \isavar{E}\ \isavar{P}\ \isavar{t}{\isacharsemicolon}{\kern0pt}\ {\isasymAnd}\isabound{v}{\isachardot}{\kern0pt}\ \isaconst{sri{\isacharunderscore}{\kern0pt}ok}\ \isavar{E}\ \isavar{P}\ {\isacharparenleft}{\kern0pt}\isavar{f}\ \isabound{v}{\isacharparenright}{\kern0pt}{\isasymrbrakk}\ {\isasymLongrightarrow}\ \isaconst{sri{\isacharunderscore}{\kern0pt}ok}\ \isavar{E}\ \isavar{P}\ {\isacharparenleft}{\kern0pt}\isaconst{trm{\isacharunderscore}{\kern0pt}subf}\ \isavar{f}\ \isavar{t}{\isacharparenright}{\kern0pt}}%
}%
\SNIP{Hybrids-Paper-Statements:thm:grk-ok-subf-rev+1-0}{%
\isakeywordONE{thm}\isamarkupfalse%
\ grk{\isacharunderscore}{\kern0pt}ok{\isacharunderscore}{\kern0pt}subf{\isacharunderscore}{\kern0pt}rev%
\isanewline%
}%
\SNIP{Hybrids-Paper-Statements:thm:grk-ok-subf-rev+1-1}{%
\isa{{\isasymlbrakk}\isaconst{grk{\isacharunderscore}{\kern0pt}cod}\ \isavar{E}{\isacharsemicolon}{\kern0pt}\ \isaconst{sri{\isacharunderscore}{\kern0pt}ok}\ \isavar{E}\ \isavar{P}\ {\isacharparenleft}{\kern0pt}\isaconst{trm{\isacharunderscore}{\kern0pt}subf}\ \isavar{f}\ \isavar{t}{\isacharparenright}{\kern0pt}{\isasymrbrakk}\ {\isasymLongrightarrow}\ \isaconst{sri{\isacharunderscore}{\kern0pt}ok}\ \isavar{E}\ \isavar{P}\ \isavar{t}}%
}%
\SNIP{Hybrids-Paper-Statements:context:gsem-sound+2-0}{%
\isakeywordONE{context}\isamarkupfalse%
\ gsem{\isacharunderscore}{\kern0pt}sound%
}%
\SNIP{Hybrids-Paper-Statements:thm:gs-omega-true+1-0}{%
\isakeywordONE{thm}\isamarkupfalse%
\ gs{\isacharunderscore}{\kern0pt}omega{\isacharunderscore}{\kern0pt}true%
\isanewline%
}%
\SNIP{Hybrids-Paper-Statements:thm:gs-omega-true+1-1}{%
\isa{{\isasymlbrakk}\isaconst{gsem{\isacharunderscore}{\kern0pt}sound}\ \isavar{S}\ \isavar{X}{\isacharsemicolon}{\kern0pt}\ \isaconst{prf{\isacharunderscore}{\kern0pt}derives{\isachardot}{\kern0pt}entails}\ \isavar{S}\ {\isasymemptyset}\ \isavar{c}{\isasymrbrakk}\ {\isasymLongrightarrow}\ \isaconst{omv}\ \isavar{c}\ {\isasymlbrace}\isaconst{True}{\isasymrbrace}}%
}%
\SNIP{Hybrids-Paper-Statements:context:gsem+2-0}{%
\isakeywordONE{context}\isamarkupfalse%
\ gsem%
}%
\SNIP{Hybrids-Paper-Statements:thm:gs-rga-step+1-0}{%
\isakeywordONE{thm}\isamarkupfalse%
\ gs{\isacharunderscore}{\kern0pt}rga{\isacharunderscore}{\kern0pt}step%
\isanewline%
}%
\SNIP{Hybrids-Paper-Statements:thm:gs-rga-step+1-1}{%
\isa{{\isasymlbrakk}\isaconst{gsem}\ \isavar{S}{\isacharsemicolon}{\kern0pt}\ \isaconst{prf{\isacharunderscore}{\kern0pt}derives{\isachardot}{\kern0pt}valid}\ \isavar{S}\ \isavar{P{\isacharprime}{\kern0pt}}{\isacharsemicolon}{\kern0pt}\ \isavar{P{\isacharprime}{\kern0pt}}\ {\isasymD}{\isasymlbrakk}\isavar{H}\ {\isasymturnstile}\ \isavar{c}{\isasymrbrakk}{\isacharsemicolon}{\kern0pt}\ {\isasymAnd}\isabound{H}\ \isabound{c}{\isachardot}{\kern0pt}\ {\isasymlbrakk}\isavar{P{\isacharprime}{\kern0pt}}\ {\isasymC}{\isasymlbrakk}\isabound{H}\ {\isasymturnstile}\ \isabound{c}{\isasymrbrakk}{\isacharsemicolon}{\kern0pt}\ \isaconst{wfc}\ \isabound{H}{\isasymrbrakk}\ {\isasymLongrightarrow}\ \isaconst{gsem{\isachardot}{\kern0pt}gowsjt}\ \isavar{S}\ \isabound{H}\ \isabound{c}{\isacharsemicolon}{\kern0pt}\ \isaconst{wfc}\ \isavar{H}{\isasymrbrakk}\ {\isasymLongrightarrow}\ \isaconst{gsem{\isachardot}{\kern0pt}gowsjt}\ \isavar{S}\ \isavar{H}\ \isavar{c}}%
}%
\SNIP{Hybrids-Paper-Statements:thm:gwhev-gwosr-complete+1-0}{%
\isakeywordONE{thm}\isamarkupfalse%
\ gwhev{\isacharunderscore}{\kern0pt}gwosr{\isacharunderscore}{\kern0pt}complete%
\isanewline%
}%
\SNIP{Hybrids-Paper-Statements:thm:gwhev-gwosr-complete+1-1}{%
\isa{{\isasymlbrakk}\isaconst{gsem}\ \isavar{S}{\isacharsemicolon}{\kern0pt}\ \isaconst{gsem{\isachardot}{\kern0pt}gwhev}\ \isavar{S}\ \isavar{s}\ \isavar{t}\ \isavar{w}{\isasymrbrakk}\ {\isasymLongrightarrow}\ \isaconst{wft}\ \isavar{t}\ {\isasymlongrightarrow}\ \isaconst{gsem{\isachardot}{\kern0pt}gwhev{\isacharunderscore}{\kern0pt}ok}\ \isavar{S}\ \isavar{t}\ \isavar{w}\isasep\isanewline%
}%
\SNIP{Hybrids-Paper-Statements:thm:gwhev-gwosr-complete+1-2}{%
{\isasymlbrakk}\isaconst{gsem}\ \isavar{S}{\isacharsemicolon}{\kern0pt}\ \isaconst{gsem{\isachardot}{\kern0pt}gwosr}\ \isavar{S}\ \isavar{s}\ \isavar{a}\ \isavar{r}{\isasymrbrakk}\ {\isasymLongrightarrow}\ \isaconst{wft}\ \isavar{a}\ {\isasymlongrightarrow}\ \isaconst{prf{\isacharunderscore}{\kern0pt}derives{\isachardot}{\kern0pt}entails}\ \isavar{S}\ {\isasymemptyset}\ {\isacharparenleft}{\kern0pt}\isavar{a}\ \isactrlbold {\isacharequal}{\kern0pt}\ \isactrlbold n\isavar{r}{\isacharparenright}{\kern0pt}}%
}%
\SNIP{Hybrids-Paper-Statements:context:wellorder+2-0}{%
\isakeywordONE{context}\isamarkupfalse%
\ wellorder%
}%
\SNIP{Hybrids-Paper-Statements:thm:less-induct+1-0}{%
\isakeywordONE{thm}\isamarkupfalse%
\ less{\isacharunderscore}{\kern0pt}induct%
\isanewline%
}%
\SNIP{Hybrids-Paper-Statements:thm:less-induct+1-1}{%
\isa{{\isasymlbrakk}\isaconst{class{\isachardot}{\kern0pt}wellorder}\ \isavar{less{\isacharunderscore}{\kern0pt}eq}\ \isavar{less}{\isacharsemicolon}{\kern0pt}\ {\isasymAnd}\isabound{x}{\isachardot}{\kern0pt}\ {\isacharparenleft}{\kern0pt}{\isasymAnd}\isabound{y}{\isachardot}{\kern0pt}\ \isavar{less}\ \isabound{y}\ \isabound{x}\ {\isasymLongrightarrow}\ \isavar{P}\ \isabound{y}{\isacharparenright}{\kern0pt}\ {\isasymLongrightarrow}\ \isavar{P}\ \isabound{x}{\isasymrbrakk}\ {\isasymLongrightarrow}\ \isavar{P}\ \isavar{a}}%
}%
\SNIP{Hybrids-Paper-Statements:context:oga+7-0}{%
\isakeywordONE{context}\isamarkupfalse%
\ oga%
}%
\SNIP{Hybrids-Paper-Statements:thm:ofam-decided+1-0}{%
\isakeywordONE{thm}\isamarkupfalse%
\ ofam{\isacharunderscore}{\kern0pt}decided%
\isanewline%
}%
\SNIP{Hybrids-Paper-Statements:thm:ofam-decided+1-1}{%
\isa{{\isasymemptyset}\ {\isasymturnstile}\ \isactrlbold A\ \isactrlbold {\isasymcdot}\ \isaconst{rga{\isachardot}{\kern0pt}ofam}\ \isavar{x}\ \isactrlbold B}%
}%
\SNIP{Hybrids-Paper-Statements:thm:ir-false-eqE+7-0}{%
\isakeywordONE{thm}\isamarkupfalse%
\ ir{\isacharunderscore}{\kern0pt}false{\isacharunderscore}{\kern0pt}eqE%
\isanewline%
}%
\SNIP{Hybrids-Paper-Statements:thm:ir-false-eqE+7-1}{%
\isa{\isavar{{\isasymGamma}}\ {\isasymturnstile}\ \isavar{a}\ \isactrlbold {\isacharequal}{\kern0pt}\ \isactrlbold n{\isadigit{0}}\ {\isasymLongrightarrow}\ \isavar{{\isasymGamma}}\ {\isasymturnstile}\ \isactrlbold {\isasymnot}\isavar{a}}%
}%
\SNIP{Hybrids-Paper-Statements:thm:ir-false-eqI+7-0}{%
\isakeywordONE{thm}\isamarkupfalse%
\ ir{\isacharunderscore}{\kern0pt}false{\isacharunderscore}{\kern0pt}eqI%
\isanewline%
}%
\SNIP{Hybrids-Paper-Statements:thm:ir-false-eqI+7-1}{%
\isa{\isavar{{\isasymGamma}}\ {\isasymturnstile}\ \isactrlbold {\isasymnot}\isavar{a}\ {\isasymLongrightarrow}\ \isavar{{\isasymGamma}}\ {\isasymturnstile}\ \isavar{a}\ \isactrlbold {\isacharequal}{\kern0pt}\ \isactrlbold n{\isadigit{0}}}%
}%
\SNIP{Hybrids-Paper-Statements:context:prf-ga-nat-zero+1-0}{%
\isakeywordONE{context}\isamarkupfalse%
\ prf{\isacharunderscore}{\kern0pt}ga{\isacharunderscore}{\kern0pt}nat{\isacharunderscore}{\kern0pt}zero%
}%
\SNIP{Hybrids-Paper-Statements:thm:pr-0+1-0}{%
\isakeywordONE{thm}\isamarkupfalse%
\ pr{\isacharunderscore}{\kern0pt}{\isadigit{0}}%
\isanewline%
}%
\SNIP{Hybrids-Paper-Statements:thm:pr-0+1-1}{%
\isa{\isaconst{prf{\isacharunderscore}{\kern0pt}ga{\isacharunderscore}{\kern0pt}nat{\isacharunderscore}{\kern0pt}zero}\ \isavar{derives}\ \isavar{trm{\isadigit{0}}{\isachardot}{\kern0pt}{\isadigit{0}}}\ \isavar{trmNat}\ {\isasymLongrightarrow}\ \isavar{derives}\ \isavar{P}\ \isavar{{\isasymGamma}}\ {\isacharparenleft}{\kern0pt}\isavar{trmNat}\ \isavar{trm{\isadigit{0}}{\isachardot}{\kern0pt}{\isadigit{0}}}{\isacharparenright}{\kern0pt}}%
}%
\SNIP{Hybrids-Paper-Statements:context:rim-kit+2-0}{%
\isakeywordONE{context}\isamarkupfalse%
\ rim{\isacharunderscore}{\kern0pt}kit%
}%
\SNIP{Hybrids-Paper-Statements:thm:rim-cm-val-fun+1-0}{%
\isakeywordONE{thm}\isamarkupfalse%
\ rim{\isacharunderscore}{\kern0pt}cm{\isacharunderscore}{\kern0pt}val{\isacharunderscore}{\kern0pt}fun%
\isanewline%
}%
\SNIP{Hybrids-Paper-Statements:thm:rim-cm-val-fun+1-1}{%
\isa{{\isasymlbrakk}\isaconst{rim{\isacharunderscore}{\kern0pt}kit}\ \isavar{W}\ \isavar{HS}\ \isavar{ent}{\isacharsemicolon}{\kern0pt}\ \isavar{ent}\ \isavar{{\isasymGamma}}\ {\isacharparenleft}{\kern0pt}\isavar{c}\ \isactrlbold N{\isacharparenright}{\kern0pt}{\isacharsemicolon}{\kern0pt}\ \isavar{ent}\ \isavar{{\isasymGamma}}\ {\isacharparenleft}{\kern0pt}\isavar{v}\ \isactrlbold N{\isacharparenright}{\kern0pt}{\isacharsemicolon}{\kern0pt}\ \isavar{ent}\ \isavar{{\isasymGamma}}\ {\isacharparenleft}{\kern0pt}\isavar{w}\ \isactrlbold N{\isacharparenright}{\kern0pt}{\isacharsemicolon}{\kern0pt}\ \isavar{ent}\ \isavar{{\isasymGamma}}\ {\isacharparenleft}{\kern0pt}\isaconst{rga{\isachardot}{\kern0pt}cmVal}\ \isavar{c}\ \isavar{v}{\isacharparenright}{\kern0pt}{\isacharsemicolon}{\kern0pt}\ \isavar{ent}\ \isavar{{\isasymGamma}}\ {\isacharparenleft}{\kern0pt}\isaconst{rga{\isachardot}{\kern0pt}cmVal}\ \isavar{c}\ \isavar{w}{\isacharparenright}{\kern0pt}{\isasymrbrakk}\ {\isasymLongrightarrow}\ \isavar{ent}\ \isavar{{\isasymGamma}}\ {\isacharparenleft}{\kern0pt}\isavar{v}\ \isactrlbold {\isacharequal}{\kern0pt}\ \isavar{w}{\isacharparenright}{\kern0pt}}%
}%
\SNIP{Hybrids-Paper-Statements:context:sri-host0+5-0}{%
\isakeywordONE{context}\isamarkupfalse%
\ sri{\isacharunderscore}{\kern0pt}host{\isadigit{0}}%
}%
\SNIP{Hybrids-Paper-Statements:thm:rkh-vcr+1-0}{%
\isakeywordONE{thm}\isamarkupfalse%
\ rkh{\isacharunderscore}{\kern0pt}vcr%
\isanewline%
}%
\SNIP{Hybrids-Paper-Statements:thm:rkh-vcr+1-1}{%
\isa{{\isasymlbrakk}\isaconst{sri{\isacharunderscore}{\kern0pt}host{\isadigit{0}}}\ \isavar{slt}\ \isavar{sR}\ \isavar{E}\ \isavar{ar}\ \isavar{lv}\ \isavar{ante}\ \isavar{X}{\isacharsemicolon}{\kern0pt}\ \isaconst{sri{\isacharunderscore}{\kern0pt}host{\isachardot}{\kern0pt}rkh}\ \isavar{E}\ \isavar{ar}\ \isavar{lv}\ \isavar{ante}\ \isavar{X}\ {\isacharparenleft}{\kern0pt}{\isasymlambda}{\isacharunderscore}{\kern0pt}\ {\isacharunderscore}{\kern0pt}{\isachardot}{\kern0pt}\ {\isacharbrackleft}{\kern0pt}{\isacharbrackright}{\kern0pt}{\isacharparenright}{\kern0pt}\ \isavar{L}\ \isavar{Kp}\ \isavar{s}\ \isavar{Xs}\ \isavar{w}{\isasymrbrakk}\ {\isasymLongrightarrow}\ {\isasymforall}\isabound{Z}{\isachardot}{\kern0pt}\ \isaconst{sri{\isacharunderscore}{\kern0pt}host{\isachardot}{\kern0pt}sri{\isacharunderscore}{\kern0pt}vcrd}\ \isavar{E}\ \isavar{ar}\ \isavar{lv}\ \isavar{ante}\ \isavar{X}\ {\isacharparenleft}{\kern0pt}{\isasymlambda}{\isacharunderscore}{\kern0pt}\ {\isacharunderscore}{\kern0pt}{\isachardot}{\kern0pt}\ {\isacharbrackleft}{\kern0pt}{\isacharbrackright}{\kern0pt}{\isacharparenright}{\kern0pt}\ \isavar{L}\ \isavar{Kp}\ {\isadigit{0}}\ \isavar{Xs}\ \isabound{Z}\ {\isasymlongrightarrow}\ {\isacharparenleft}{\kern0pt}{\isasymexists}\isabound{s{\isadigit{2}}}\ \isabound{w{\isadigit{2}}}{\isachardot}{\kern0pt}\ \isaconst{sri{\isacharunderscore}{\kern0pt}host{\isachardot}{\kern0pt}rkh}\ \isavar{E}\ \isavar{ar}\ \isavar{lv}\ \isavar{ante}\ \isavar{X}\ {\isacharparenleft}{\kern0pt}{\isasymlambda}{\isacharunderscore}{\kern0pt}\ {\isacharunderscore}{\kern0pt}{\isachardot}{\kern0pt}\ {\isacharbrackleft}{\kern0pt}{\isacharbrackright}{\kern0pt}{\isacharparenright}{\kern0pt}\ \isavar{L}\ \isavar{Kp}\ \isabound{s{\isadigit{2}}}\ \isabound{Z}\ \isabound{w{\isadigit{2}}}\ {\isasymand}\ \isaconst{sri{\isacharunderscore}{\kern0pt}host{\isadigit{0}}{\isachardot}{\kern0pt}sri{\isacharunderscore}{\kern0pt}hrel}\ \isavar{E}\ \isavar{ar}\ \isavar{lv}\ \isavar{ante}\ \isavar{X}\ \isavar{L}\ \isavar{Kp}\ \isavar{w}\ \isabound{w{\isadigit{2}}}{\isacharparenright}{\kern0pt}}%
}%
\SNIP{Hybrids-Paper-Statements:thm:rko-vcr+1-0}{%
\isakeywordONE{thm}\isamarkupfalse%
\ rko{\isacharunderscore}{\kern0pt}vcr%
\isanewline%
}%
\SNIP{Hybrids-Paper-Statements:thm:rko-vcr+1-1}{%
\isa{{\isasymlbrakk}\isaconst{sri{\isacharunderscore}{\kern0pt}host{\isadigit{0}}}\ \isavar{slt}\ \isavar{sR}\ \isavar{E}\ \isavar{ar}\ \isavar{lv}\ \isavar{ante}\ \isavar{X}{\isacharsemicolon}{\kern0pt}\ \isaconst{sri{\isacharunderscore}{\kern0pt}host{\isachardot}{\kern0pt}rko}\ \isavar{E}\ \isavar{ar}\ \isavar{lv}\ \isavar{ante}\ \isavar{X}\ {\isacharparenleft}{\kern0pt}{\isasymlambda}{\isacharunderscore}{\kern0pt}\ {\isacharunderscore}{\kern0pt}{\isachardot}{\kern0pt}\ {\isacharbrackleft}{\kern0pt}{\isacharbrackright}{\kern0pt}{\isacharparenright}{\kern0pt}\ \isavar{L}\ \isavar{Kp}\ \isavar{s}\ \isavar{Xs}\ \isavar{r}{\isasymrbrakk}\ {\isasymLongrightarrow}\ {\isasymforall}\isabound{Z}{\isachardot}{\kern0pt}\ \isaconst{sri{\isacharunderscore}{\kern0pt}host{\isachardot}{\kern0pt}sri{\isacharunderscore}{\kern0pt}vcrd}\ \isavar{E}\ \isavar{ar}\ \isavar{lv}\ \isavar{ante}\ \isavar{X}\ {\isacharparenleft}{\kern0pt}{\isasymlambda}{\isacharunderscore}{\kern0pt}\ {\isacharunderscore}{\kern0pt}{\isachardot}{\kern0pt}\ {\isacharbrackleft}{\kern0pt}{\isacharbrackright}{\kern0pt}{\isacharparenright}{\kern0pt}\ \isavar{L}\ \isavar{Kp}\ {\isadigit{0}}\ \isavar{Xs}\ \isabound{Z}\ {\isasymlongrightarrow}\ {\isacharparenleft}{\kern0pt}{\isasymexists}\isabound{s{\isadigit{2}}}{\isachardot}{\kern0pt}\ \isaconst{sri{\isacharunderscore}{\kern0pt}host{\isachardot}{\kern0pt}rko}\ \isavar{E}\ \isavar{ar}\ \isavar{lv}\ \isavar{ante}\ \isavar{X}\ {\isacharparenleft}{\kern0pt}{\isasymlambda}{\isacharunderscore}{\kern0pt}\ {\isacharunderscore}{\kern0pt}{\isachardot}{\kern0pt}\ {\isacharbrackleft}{\kern0pt}{\isacharbrackright}{\kern0pt}{\isacharparenright}{\kern0pt}\ \isavar{L}\ \isavar{Kp}\ \isabound{s{\isadigit{2}}}\ \isabound{Z}\ \isavar{r}{\isacharparenright}{\kern0pt}}%
}%
\SNIP{Hybrids-Paper-Statements:thm:rko-vcr-ex+1-0}{%
\isakeywordONE{thm}\isamarkupfalse%
\ rko{\isacharunderscore}{\kern0pt}vcr{\isacharunderscore}{\kern0pt}ex%
\isanewline%
}%
\SNIP{Hybrids-Paper-Statements:thm:rko-vcr-ex+1-1}{%
\isa{{\isasymlbrakk}\isaconst{sri{\isacharunderscore}{\kern0pt}host{\isadigit{0}}}\ \isavar{slt}\ \isavar{sR}\ \isavar{E}\ \isavar{ar}\ \isavar{lv}\ \isavar{ante}\ \isavar{X}{\isacharsemicolon}{\kern0pt}\ \isaconst{sri{\isacharunderscore}{\kern0pt}host{\isachardot}{\kern0pt}rko}\ \isavar{E}\ \isavar{ar}\ \isavar{lv}\ \isavar{ante}\ \isavar{X}\ {\isacharparenleft}{\kern0pt}{\isasymlambda}{\isacharunderscore}{\kern0pt}\ {\isacharunderscore}{\kern0pt}{\isachardot}{\kern0pt}\ {\isacharbrackleft}{\kern0pt}{\isacharbrackright}{\kern0pt}{\isacharparenright}{\kern0pt}\ \isavar{L}\ \isavar{Kp}\ \isavar{s}\ \isavar{Xs}\ \isavar{r}{\isacharsemicolon}{\kern0pt}\ \isaconst{sri{\isacharunderscore}{\kern0pt}host{\isachardot}{\kern0pt}sri{\isacharunderscore}{\kern0pt}vcrd}\ \isavar{E}\ \isavar{ar}\ \isavar{lv}\ \isavar{ante}\ \isavar{X}\ {\isacharparenleft}{\kern0pt}{\isasymlambda}{\isacharunderscore}{\kern0pt}\ {\isacharunderscore}{\kern0pt}{\isachardot}{\kern0pt}\ {\isacharbrackleft}{\kern0pt}{\isacharbrackright}{\kern0pt}{\isacharparenright}{\kern0pt}\ \isavar{L}\ \isavar{Kp}\ {\isadigit{0}}\ \isavar{Xs}\ \isavar{Z}{\isasymrbrakk}\ {\isasymLongrightarrow}\ {\isasymexists}\isabound{s{\isadigit{2}}}{\isachardot}{\kern0pt}\ \isaconst{sri{\isacharunderscore}{\kern0pt}host{\isachardot}{\kern0pt}rko}\ \isavar{E}\ \isavar{ar}\ \isavar{lv}\ \isavar{ante}\ \isavar{X}\ {\isacharparenleft}{\kern0pt}{\isasymlambda}{\isacharunderscore}{\kern0pt}\ {\isacharunderscore}{\kern0pt}{\isachardot}{\kern0pt}\ {\isacharbrackleft}{\kern0pt}{\isacharbrackright}{\kern0pt}{\isacharparenright}{\kern0pt}\ \isavar{L}\ \isavar{Kp}\ \isabound{s{\isadigit{2}}}\ \isavar{Z}\ \isavar{r}}%
}%
\SNIP{Hybrids-Paper-Statements:thm:sri-I-sound+1-0}{%
\isakeywordONE{thm}\isamarkupfalse%
\ sri{\isacharunderscore}{\kern0pt}I{\isacharunderscore}{\kern0pt}sound%
\isanewline%
}%
\SNIP{Hybrids-Paper-Statements:thm:sri-I-sound+1-1}{%
\isa{{\isasymlbrakk}\isaconst{sri{\isacharunderscore}{\kern0pt}host{\isadigit{0}}}\ \isavar{slt}\ \isavar{sR}\ \isavar{E}\ \isavar{ar}\ \isavar{lv}\ \isavar{ante}\ \isavar{X}{\isacharsemicolon}{\kern0pt}\ \isavar{k}\ {\isasymin}\ \isavar{E}{\isacharsemicolon}{\kern0pt}\ \isaconst{length}\ \isavar{ts}\ {\isacharequal}{\kern0pt}\ \isavar{ar}\ \isavar{k}{\isacharsemicolon}{\kern0pt}\ \isaconst{wfcW}\ {\isacharparenleft}{\kern0pt}\isaconst{wftx}\ \isavar{E}{\isacharparenright}{\kern0pt}\ \isavar{{\isasymGamma}}{\isacharsemicolon}{\kern0pt}\ {\isasymforall}\isabound{t}{\isasymin}\isaconst{set}\ \isavar{ts}{\isachardot}{\kern0pt}\ \isaconst{prf{\isacharunderscore}{\kern0pt}derives{\isachardot}{\kern0pt}entails}\ {\isacharparenleft}{\kern0pt}\isaconst{sri{\isacharunderscore}{\kern0pt}host{\isachardot}{\kern0pt}sri{\isacharunderscore}{\kern0pt}derives}\ \isavar{E}\ \isavar{ar}\ \isavar{ante}\ \isavar{X}\ {\isacharparenleft}{\kern0pt}{\isasymlambda}{\isacharunderscore}{\kern0pt}\ {\isacharunderscore}{\kern0pt}{\isachardot}{\kern0pt}\ {\isacharbrackleft}{\kern0pt}{\isacharbrackright}{\kern0pt}{\isacharparenright}{\kern0pt}{\isacharparenright}{\kern0pt}\ \isavar{{\isasymGamma}}\ {\isacharparenleft}{\kern0pt}\isabound{t}\ \isactrlbold N{\isacharparenright}{\kern0pt}{\isacharsemicolon}{\kern0pt}\ {\isasymforall}\isabound{t}{\isasymin}\isaconst{set}\ \isavar{ts}{\isachardot}{\kern0pt}\ \isaconst{sri{\isacharunderscore}{\kern0pt}host{\isachardot}{\kern0pt}sri{\isacharunderscore}{\kern0pt}owsjt}\ \isavar{slt}\ \isavar{E}\ \isavar{ar}\ \isavar{lv}\ \isavar{ante}\ \isavar{X}\ {\isacharparenleft}{\kern0pt}{\isasymlambda}{\isacharunderscore}{\kern0pt}\ {\isacharunderscore}{\kern0pt}{\isachardot}{\kern0pt}\ {\isacharbrackleft}{\kern0pt}{\isacharbrackright}{\kern0pt}{\isacharparenright}{\kern0pt}\ \isavar{{\isasymGamma}}\ {\isacharparenleft}{\kern0pt}\isabound{t}\ \isactrlbold N{\isacharparenright}{\kern0pt}{\isacharsemicolon}{\kern0pt}\ \isaconst{prf{\isacharunderscore}{\kern0pt}derives{\isachardot}{\kern0pt}entails}\ {\isacharparenleft}{\kern0pt}\isaconst{sri{\isacharunderscore}{\kern0pt}host{\isachardot}{\kern0pt}sri{\isacharunderscore}{\kern0pt}derives}\ \isavar{E}\ \isavar{ar}\ \isavar{ante}\ \isavar{X}\ {\isacharparenleft}{\kern0pt}{\isasymlambda}{\isacharunderscore}{\kern0pt}\ {\isacharunderscore}{\kern0pt}{\isachardot}{\kern0pt}\ {\isacharbrackleft}{\kern0pt}{\isacharbrackright}{\kern0pt}{\isacharparenright}{\kern0pt}{\isacharparenright}{\kern0pt}\ {\isacharparenleft}{\kern0pt}\isavar{ante}\ \isavar{k}\ \isavar{ts}\ {\isasymtriangleright}\ \isavar{{\isasymGamma}}{\isacharparenright}{\kern0pt}\ \isavar{b}{\isacharsemicolon}{\kern0pt}\ \isaconst{sri{\isacharunderscore}{\kern0pt}host{\isachardot}{\kern0pt}sri{\isacharunderscore}{\kern0pt}owsjt}\ \isavar{slt}\ \isavar{E}\ \isavar{ar}\ \isavar{lv}\ \isavar{ante}\ \isavar{X}\ {\isacharparenleft}{\kern0pt}{\isasymlambda}{\isacharunderscore}{\kern0pt}\ {\isacharunderscore}{\kern0pt}{\isachardot}{\kern0pt}\ {\isacharbrackleft}{\kern0pt}{\isacharbrackright}{\kern0pt}{\isacharparenright}{\kern0pt}\ {\isacharparenleft}{\kern0pt}\isavar{ante}\ \isavar{k}\ \isavar{ts}\ {\isasymtriangleright}\ \isavar{{\isasymGamma}}{\isacharparenright}{\kern0pt}\ \isavar{b}{\isasymrbrakk}\ {\isasymLongrightarrow}\ \isaconst{sri{\isacharunderscore}{\kern0pt}host{\isachardot}{\kern0pt}sri{\isacharunderscore}{\kern0pt}owsjt}\ \isavar{slt}\ \isavar{E}\ \isavar{ar}\ \isavar{lv}\ \isavar{ante}\ \isavar{X}\ {\isacharparenleft}{\kern0pt}{\isasymlambda}{\isacharunderscore}{\kern0pt}\ {\isacharunderscore}{\kern0pt}{\isachardot}{\kern0pt}\ {\isacharbrackleft}{\kern0pt}{\isacharbrackright}{\kern0pt}{\isacharparenright}{\kern0pt}\ \isavar{{\isasymGamma}}\ {\isacharparenleft}{\kern0pt}\isaconst{sri{\isacharunderscore}{\kern0pt}F}\ \isavar{k}\ \isavar{ts}\ \isavar{b}{\isacharparenright}{\kern0pt}}%
}%
\SNIP{Hybrids-Paper-Statements:thm:sri-I-step+1-0}{%
\isakeywordONE{thm}\isamarkupfalse%
\ sri{\isacharunderscore}{\kern0pt}I{\isacharunderscore}{\kern0pt}step%
\isanewline%
}%
\SNIP{Hybrids-Paper-Statements:thm:sri-I-step+1-1}{%
\isa{{\isasymlbrakk}\isaconst{sri{\isacharunderscore}{\kern0pt}host{\isadigit{0}}}\ \isavar{slt}\ \isavar{sR}\ \isavar{E}\ \isavar{ar}\ \isavar{lv}\ \isavar{ante}\ \isavar{X}{\isacharsemicolon}{\kern0pt}\ \isaconst{prf{\isacharunderscore}{\kern0pt}derives{\isachardot}{\kern0pt}valid}\ {\isacharparenleft}{\kern0pt}\isaconst{sri{\isacharunderscore}{\kern0pt}host{\isachardot}{\kern0pt}sri{\isacharunderscore}{\kern0pt}derives}\ \isavar{E}\ \isavar{ar}\ \isavar{ante}\ \isavar{X}\ {\isacharparenleft}{\kern0pt}{\isasymlambda}{\isacharunderscore}{\kern0pt}\ {\isacharunderscore}{\kern0pt}{\isachardot}{\kern0pt}\ {\isacharbrackleft}{\kern0pt}{\isacharbrackright}{\kern0pt}{\isacharparenright}{\kern0pt}{\isacharparenright}{\kern0pt}\ \isavar{P{\isacharprime}{\kern0pt}}{\isacharsemicolon}{\kern0pt}\ \isaconst{sri{\isacharunderscore}{\kern0pt}tab{\isachardot}{\kern0pt}sri{\isacharunderscore}{\kern0pt}I}\ \isavar{E}\ \isavar{ar}\ \isavar{ante}\ \isavar{P{\isacharprime}{\kern0pt}}\ \isavar{H}\ \isavar{c}{\isacharsemicolon}{\kern0pt}\ {\isasymAnd}\isabound{H}\ \isabound{c}{\isachardot}{\kern0pt}\ {\isasymlbrakk}\isavar{P{\isacharprime}{\kern0pt}}\ {\isasymC}{\isasymlbrakk}\isabound{H}\ {\isasymturnstile}\ \isabound{c}{\isasymrbrakk}{\isacharsemicolon}{\kern0pt}\ \isaconst{wfcW}\ {\isacharparenleft}{\kern0pt}\isaconst{wftx}\ \isavar{E}{\isacharparenright}{\kern0pt}\ \isabound{H}{\isasymrbrakk}\ {\isasymLongrightarrow}\ \isaconst{sri{\isacharunderscore}{\kern0pt}host{\isachardot}{\kern0pt}sri{\isacharunderscore}{\kern0pt}owsjt}\ \isavar{slt}\ \isavar{E}\ \isavar{ar}\ \isavar{lv}\ \isavar{ante}\ \isavar{X}\ {\isacharparenleft}{\kern0pt}{\isasymlambda}{\isacharunderscore}{\kern0pt}\ {\isacharunderscore}{\kern0pt}{\isachardot}{\kern0pt}\ {\isacharbrackleft}{\kern0pt}{\isacharbrackright}{\kern0pt}{\isacharparenright}{\kern0pt}\ \isabound{H}\ \isabound{c}{\isacharsemicolon}{\kern0pt}\ \isaconst{wfcW}\ {\isacharparenleft}{\kern0pt}\isaconst{wftx}\ \isavar{E}{\isacharparenright}{\kern0pt}\ \isavar{H}{\isasymrbrakk}\ {\isasymLongrightarrow}\ \isaconst{sri{\isacharunderscore}{\kern0pt}host{\isachardot}{\kern0pt}sri{\isacharunderscore}{\kern0pt}owsjt}\ \isavar{slt}\ \isavar{E}\ \isavar{ar}\ \isavar{lv}\ \isavar{ante}\ \isavar{X}\ {\isacharparenleft}{\kern0pt}{\isasymlambda}{\isacharunderscore}{\kern0pt}\ {\isacharunderscore}{\kern0pt}{\isachardot}{\kern0pt}\ {\isacharbrackleft}{\kern0pt}{\isacharbrackright}{\kern0pt}{\isacharparenright}{\kern0pt}\ \isavar{H}\ \isavar{c}}%
}%
\SNIP{Hybrids-Paper-Statements:thm:sri-cfix-conditional+1-0}{%
\isakeywordONE{thm}\isamarkupfalse%
\ sri{\isacharunderscore}{\kern0pt}cfix{\isacharunderscore}{\kern0pt}conditional%
\isanewline%
}%
\SNIP{Hybrids-Paper-Statements:thm:sri-cfix-conditional+1-1}{%
\isa{{\isasymlbrakk}\isaconst{sri{\isacharunderscore}{\kern0pt}host{\isadigit{0}}}\ \isavar{slt}\ \isavar{sR}\ \isavar{E}\ \isavar{ar}\ \isavar{lv}\ \isavar{ante}\ \isavar{X}{\isacharsemicolon}{\kern0pt}\ \isavar{k}\ {\isasymin}\ \isavar{E}{\isacharsemicolon}{\kern0pt}\ \isavar{ar}\ \isavar{k}\ {\isacharequal}{\kern0pt}\ {\isadigit{1}}{\isacharsemicolon}{\kern0pt}\ {\isasymAnd}\isabound{t}{\isachardot}{\kern0pt}\ \isavar{ante}\ \isavar{k}\ {\isacharbrackleft}{\kern0pt}\isabound{t}{\isacharbrackright}{\kern0pt}\ {\isacharequal}{\kern0pt}\ \isabound{t}{\isasymrbrakk}\ {\isasymLongrightarrow}\ \isaconst{prf{\isacharunderscore}{\kern0pt}derives{\isachardot}{\kern0pt}entails}\ {\isacharparenleft}{\kern0pt}\isaconst{sri{\isacharunderscore}{\kern0pt}host{\isachardot}{\kern0pt}sri{\isacharunderscore}{\kern0pt}derives}\ \isavar{E}\ \isavar{ar}\ \isavar{ante}\ \isavar{X}\ {\isacharparenleft}{\kern0pt}{\isasymlambda}{\isacharunderscore}{\kern0pt}\ {\isacharunderscore}{\kern0pt}{\isachardot}{\kern0pt}\ {\isacharbrackleft}{\kern0pt}{\isacharbrackright}{\kern0pt}{\isacharparenright}{\kern0pt}{\isacharparenright}{\kern0pt}\ {\isacharbraceleft}{\kern0pt}{\isacharbar}{\kern0pt}\isaconst{sri{\isacharunderscore}{\kern0pt}cfix}\ \isavar{k}\ \isactrlbold N{\isacharbar}{\kern0pt}{\isacharbraceright}{\kern0pt}\ {\isacharparenleft}{\kern0pt}\isactrlbold {\isadigit{0}}\ \isactrlbold {\isacharequal}{\kern0pt}\ \isactrlbold n{\isadigit{1}}{\isacharparenright}{\kern0pt}}%
}%
\SNIP{Hybrids-Paper-Statements:thm:sri-complete+1-0}{%
\isakeywordONE{thm}\isamarkupfalse%
\ sri{\isacharunderscore}{\kern0pt}complete%
\isanewline%
}%
\SNIP{Hybrids-Paper-Statements:thm:sri-complete+1-1}{%
\isa{{\isasymlbrakk}\isaconst{sri{\isacharunderscore}{\kern0pt}host{\isadigit{0}}}\ \isavar{slt}\ \isavar{sR}\ \isavar{E}\ \isavar{ar}\ \isavar{lv}\ \isavar{ante}\ \isavar{X}{\isacharsemicolon}{\kern0pt}\ \isaconst{sri{\isacharunderscore}{\kern0pt}host{\isachardot}{\kern0pt}rkh}\ \isavar{E}\ \isavar{ar}\ \isavar{lv}\ \isavar{ante}\ \isavar{X}\ {\isacharparenleft}{\kern0pt}{\isasymlambda}{\isacharunderscore}{\kern0pt}\ {\isacharunderscore}{\kern0pt}{\isachardot}{\kern0pt}\ {\isacharbrackleft}{\kern0pt}{\isacharbrackright}{\kern0pt}{\isacharparenright}{\kern0pt}\ \isavar{L}\ \isavar{Kp}\ \isavar{s}\ \isavar{t}\ \isavar{w}{\isasymrbrakk}\ {\isasymLongrightarrow}\ \isaconst{wftx}\ \isavar{E}\ \isavar{t}\ {\isasymlongrightarrow}\ \isaconst{sri{\isacharunderscore}{\kern0pt}host{\isachardot}{\kern0pt}sri{\isacharunderscore}{\kern0pt}hok}\ \isavar{E}\ \isavar{ar}\ \isavar{ante}\ \isavar{X}\ {\isacharparenleft}{\kern0pt}{\isasymlambda}{\isacharunderscore}{\kern0pt}\ {\isacharunderscore}{\kern0pt}{\isachardot}{\kern0pt}\ {\isacharbrackleft}{\kern0pt}{\isacharbrackright}{\kern0pt}{\isacharparenright}{\kern0pt}\ \isavar{t}\ \isavar{w}\isasep\isanewline%
}%
\SNIP{Hybrids-Paper-Statements:thm:sri-complete+1-2}{%
{\isasymlbrakk}\isaconst{sri{\isacharunderscore}{\kern0pt}host{\isadigit{0}}}\ \isavar{slt}\ \isavar{sR}\ \isavar{E}\ \isavar{ar}\ \isavar{lv}\ \isavar{ante}\ \isavar{X}{\isacharsemicolon}{\kern0pt}\ \isaconst{sri{\isacharunderscore}{\kern0pt}host{\isachardot}{\kern0pt}rko}\ \isavar{E}\ \isavar{ar}\ \isavar{lv}\ \isavar{ante}\ \isavar{X}\ {\isacharparenleft}{\kern0pt}{\isasymlambda}{\isacharunderscore}{\kern0pt}\ {\isacharunderscore}{\kern0pt}{\isachardot}{\kern0pt}\ {\isacharbrackleft}{\kern0pt}{\isacharbrackright}{\kern0pt}{\isacharparenright}{\kern0pt}\ \isavar{L}\ \isavar{Kp}\ \isavar{s}\ \isavar{a}\ \isavar{r}{\isasymrbrakk}\ {\isasymLongrightarrow}\ \isaconst{wftx}\ \isavar{E}\ \isavar{a}\ {\isasymlongrightarrow}\ \isaconst{prf{\isacharunderscore}{\kern0pt}derives{\isachardot}{\kern0pt}entails}\ {\isacharparenleft}{\kern0pt}\isaconst{sri{\isacharunderscore}{\kern0pt}host{\isachardot}{\kern0pt}sri{\isacharunderscore}{\kern0pt}derives}\ \isavar{E}\ \isavar{ar}\ \isavar{ante}\ \isavar{X}\ {\isacharparenleft}{\kern0pt}{\isasymlambda}{\isacharunderscore}{\kern0pt}\ {\isacharunderscore}{\kern0pt}{\isachardot}{\kern0pt}\ {\isacharbrackleft}{\kern0pt}{\isacharbrackright}{\kern0pt}{\isacharparenright}{\kern0pt}{\isacharparenright}{\kern0pt}\ {\isasymemptyset}\ {\isacharparenleft}{\kern0pt}\isavar{a}\ \isactrlbold {\isacharequal}{\kern0pt}\ \isactrlbold n\isavar{r}{\isacharparenright}{\kern0pt}}%
}%
\SNIP{Hybrids-Paper-Statements:thm:sri-complete-val+1-0}{%
\isakeywordONE{thm}\isamarkupfalse%
\ sri{\isacharunderscore}{\kern0pt}complete{\isacharunderscore}{\kern0pt}val%
\isanewline%
}%
\SNIP{Hybrids-Paper-Statements:thm:sri-complete-val+1-1}{%
\isa{{\isasymlbrakk}\isaconst{sri{\isacharunderscore}{\kern0pt}host{\isadigit{0}}}\ \isavar{slt}\ \isavar{sR}\ \isavar{E}\ \isavar{ar}\ \isavar{lv}\ \isavar{ante}\ \isavar{X}{\isacharsemicolon}{\kern0pt}\ \isaconst{sri{\isacharunderscore}{\kern0pt}host{\isachardot}{\kern0pt}rko}\ \isavar{E}\ \isavar{ar}\ \isavar{lv}\ \isavar{ante}\ \isavar{X}\ {\isacharparenleft}{\kern0pt}{\isasymlambda}{\isacharunderscore}{\kern0pt}\ {\isacharunderscore}{\kern0pt}{\isachardot}{\kern0pt}\ {\isacharbrackleft}{\kern0pt}{\isacharbrackright}{\kern0pt}{\isacharparenright}{\kern0pt}\ \isavar{L}\ \isavar{Kp}\ \isavar{s}\ \isavar{a}\ \isavar{r}{\isacharsemicolon}{\kern0pt}\ \isaconst{wftx}\ \isavar{E}\ \isavar{a}{\isasymrbrakk}\ {\isasymLongrightarrow}\ \isaconst{prf{\isacharunderscore}{\kern0pt}derives{\isachardot}{\kern0pt}entails}\ {\isacharparenleft}{\kern0pt}\isaconst{sri{\isacharunderscore}{\kern0pt}host{\isachardot}{\kern0pt}sri{\isacharunderscore}{\kern0pt}derives}\ \isavar{E}\ \isavar{ar}\ \isavar{ante}\ \isavar{X}\ {\isacharparenleft}{\kern0pt}{\isasymlambda}{\isacharunderscore}{\kern0pt}\ {\isacharunderscore}{\kern0pt}{\isachardot}{\kern0pt}\ {\isacharbrackleft}{\kern0pt}{\isacharbrackright}{\kern0pt}{\isacharparenright}{\kern0pt}{\isacharparenright}{\kern0pt}\ {\isasymemptyset}\ {\isacharparenleft}{\kern0pt}\isavar{a}\ \isactrlbold {\isacharequal}{\kern0pt}\ \isactrlbold n\isavar{r}{\isacharparenright}{\kern0pt}}%
}%
\SNIP{Hybrids-Paper-Statements:thm:sri-cong-ante+1-0}{%
\isakeywordONE{thm}\isamarkupfalse%
\ sri{\isacharunderscore}{\kern0pt}cong{\isacharunderscore}{\kern0pt}ante%
\isanewline%
}%
\SNIP{Hybrids-Paper-Statements:thm:sri-cong-ante+1-1}{%
\isa{{\isasymlbrakk}\isaconst{sri{\isacharunderscore}{\kern0pt}host{\isadigit{0}}}\ \isavar{slt}\ \isavar{sR}\ \isavar{E}\ \isavar{ar}\ \isavar{lv}\ \isavar{ante}\ \isavar{X}{\isacharsemicolon}{\kern0pt}\ \isavar{k}\ {\isasymin}\ \isavar{E}{\isacharsemicolon}{\kern0pt}\ \isaconst{length}\ \isavar{ts}\ {\isacharequal}{\kern0pt}\ \isavar{ar}\ \isavar{k}{\isacharsemicolon}{\kern0pt}\ \isaconst{length}\ \isavar{ns}\ {\isacharequal}{\kern0pt}\ \isavar{ar}\ \isavar{k}{\isacharsemicolon}{\kern0pt}\ {\isasymforall}\isabound{t}{\isasymin}\isaconst{set}\ \isavar{ts}{\isachardot}{\kern0pt}\ \isaconst{wftx}\ \isavar{E}\ \isabound{t}{\isacharsemicolon}{\kern0pt}\ {\isasymforall}\isabound{i}{\isacharless}{\kern0pt}\isavar{ar}\ \isavar{k}{\isachardot}{\kern0pt}\ {\isasymexists}\isabound{s}{\isachardot}{\kern0pt}\ \isaconst{sri{\isacharunderscore}{\kern0pt}host{\isachardot}{\kern0pt}rko}\ \isavar{E}\ \isavar{ar}\ \isavar{lv}\ \isavar{ante}\ \isavar{X}\ {\isacharparenleft}{\kern0pt}{\isasymlambda}{\isacharunderscore}{\kern0pt}\ {\isacharunderscore}{\kern0pt}{\isachardot}{\kern0pt}\ {\isacharbrackleft}{\kern0pt}{\isacharbrackright}{\kern0pt}{\isacharparenright}{\kern0pt}\ \isavar{L}\ \isavar{Kp}\ \isabound{s}\ {\isacharparenleft}{\kern0pt}\isavar{ts}\ {\isacharbang}{\kern0pt}\ \isabound{i}{\isacharparenright}{\kern0pt}\ {\isacharparenleft}{\kern0pt}\isavar{ns}\ {\isacharbang}{\kern0pt}\ \isabound{i}{\isacharparenright}{\kern0pt}{\isasymrbrakk}\ {\isasymLongrightarrow}\ {\isacharparenleft}{\kern0pt}{\isasymexists}\isabound{s}{\isachardot}{\kern0pt}\ \isaconst{sri{\isacharunderscore}{\kern0pt}host{\isachardot}{\kern0pt}rko}\ \isavar{E}\ \isavar{ar}\ \isavar{lv}\ \isavar{ante}\ \isavar{X}\ {\isacharparenleft}{\kern0pt}{\isasymlambda}{\isacharunderscore}{\kern0pt}\ {\isacharunderscore}{\kern0pt}{\isachardot}{\kern0pt}\ {\isacharbrackleft}{\kern0pt}{\isacharbrackright}{\kern0pt}{\isacharparenright}{\kern0pt}\ \isavar{L}\ \isavar{Kp}\ \isabound{s}\ {\isacharparenleft}{\kern0pt}\isavar{ante}\ \isavar{k}\ \isavar{ts}{\isacharparenright}{\kern0pt}\ {\isasymlbrace}\isaconst{True}{\isasymrbrace}{\isacharparenright}{\kern0pt}\ {\isacharequal}{\kern0pt}\ {\isacharparenleft}{\kern0pt}{\isasymexists}\isabound{s}{\isachardot}{\kern0pt}\ \isaconst{sri{\isacharunderscore}{\kern0pt}host{\isachardot}{\kern0pt}rko}\ \isavar{E}\ \isavar{ar}\ \isavar{lv}\ \isavar{ante}\ \isavar{X}\ {\isacharparenleft}{\kern0pt}{\isasymlambda}{\isacharunderscore}{\kern0pt}\ {\isacharunderscore}{\kern0pt}{\isachardot}{\kern0pt}\ {\isacharbrackleft}{\kern0pt}{\isacharbrackright}{\kern0pt}{\isacharparenright}{\kern0pt}\ \isavar{L}\ \isavar{Kp}\ \isabound{s}\ {\isacharparenleft}{\kern0pt}\isavar{ante}\ \isavar{k}\ {\isacharparenleft}{\kern0pt}\isaconst{map}\ \isaconst{trm{\isacharunderscore}{\kern0pt}num}\ \isavar{ns}{\isacharparenright}{\kern0pt}{\isacharparenright}{\kern0pt}\ {\isasymlbrace}\isaconst{True}{\isasymrbrace}{\isacharparenright}{\kern0pt}}%
}%
\SNIP{Hybrids-Paper-Statements:thm:sri-cong-ante-gen+1-0}{%
\isakeywordONE{thm}\isamarkupfalse%
\ sri{\isacharunderscore}{\kern0pt}cong{\isacharunderscore}{\kern0pt}ante{\isacharunderscore}{\kern0pt}gen%
\isanewline%
}%
\SNIP{Hybrids-Paper-Statements:thm:sri-cong-ante-gen+1-1}{%
\isa{{\isasymlbrakk}\isaconst{sri{\isacharunderscore}{\kern0pt}host{\isadigit{0}}}\ \isavar{slt}\ \isavar{sR}\ \isavar{E}\ \isavar{ar}\ \isavar{lv}\ \isavar{ante}\ \isavar{X}{\isacharsemicolon}{\kern0pt}\ \isavar{k}\ {\isasymin}\ \isavar{E}{\isacharsemicolon}{\kern0pt}\ \isaconst{length}\ \isavar{ts}\ {\isacharequal}{\kern0pt}\ \isavar{ar}\ \isavar{k}{\isacharsemicolon}{\kern0pt}\ \isaconst{length}\ \isavar{ts{\isacharprime}{\kern0pt}}\ {\isacharequal}{\kern0pt}\ \isavar{ar}\ \isavar{k}{\isacharsemicolon}{\kern0pt}\ {\isasymforall}\isabound{i}{\isacharless}{\kern0pt}\isavar{ar}\ \isavar{k}{\isachardot}{\kern0pt}\ \isaconst{sri{\isacharunderscore}{\kern0pt}host{\isachardot}{\kern0pt}sri{\isacharunderscore}{\kern0pt}vcrd}\ \isavar{E}\ \isavar{ar}\ \isavar{lv}\ \isavar{ante}\ \isavar{X}\ {\isacharparenleft}{\kern0pt}{\isasymlambda}{\isacharunderscore}{\kern0pt}\ {\isacharunderscore}{\kern0pt}{\isachardot}{\kern0pt}\ {\isacharbrackleft}{\kern0pt}{\isacharbrackright}{\kern0pt}{\isacharparenright}{\kern0pt}\ \isavar{L}\ \isavar{Kp}\ {\isadigit{0}}\ {\isacharparenleft}{\kern0pt}\isavar{ts}\ {\isacharbang}{\kern0pt}\ \isabound{i}{\isacharparenright}{\kern0pt}\ {\isacharparenleft}{\kern0pt}\isavar{ts{\isacharprime}{\kern0pt}}\ {\isacharbang}{\kern0pt}\ \isabound{i}{\isacharparenright}{\kern0pt}{\isasymrbrakk}\ {\isasymLongrightarrow}\ \isaconst{sri{\isacharunderscore}{\kern0pt}host{\isachardot}{\kern0pt}sri{\isacharunderscore}{\kern0pt}vcrd}\ \isavar{E}\ \isavar{ar}\ \isavar{lv}\ \isavar{ante}\ \isavar{X}\ {\isacharparenleft}{\kern0pt}{\isasymlambda}{\isacharunderscore}{\kern0pt}\ {\isacharunderscore}{\kern0pt}{\isachardot}{\kern0pt}\ {\isacharbrackleft}{\kern0pt}{\isacharbrackright}{\kern0pt}{\isacharparenright}{\kern0pt}\ \isavar{L}\ \isavar{Kp}\ {\isadigit{0}}\ {\isacharparenleft}{\kern0pt}\isavar{ante}\ \isavar{k}\ \isavar{ts}{\isacharparenright}{\kern0pt}\ {\isacharparenleft}{\kern0pt}\isavar{ante}\ \isavar{k}\ \isavar{ts{\isacharprime}{\kern0pt}}{\isacharparenright}{\kern0pt}}%
}%
\SNIP{Hybrids-Paper-Statements:thm:sri-derives-def0+1-0}{%
\isakeywordONE{thm}\isamarkupfalse%
\ sri{\isacharunderscore}{\kern0pt}derives{\isacharunderscore}{\kern0pt}def{\isadigit{0}}%
\isanewline%
}%
\SNIP{Hybrids-Paper-Statements:thm:sri-derives-def0+1-1}{%
\isa{\isaconst{sri{\isacharunderscore}{\kern0pt}host{\isadigit{0}}}\ \isavar{slt}\ \isavar{sR}\ \isavar{E}\ \isavar{ar}\ \isavar{lv}\ \isavar{ante}\ \isavar{X}\ {\isasymLongrightarrow}\ \isaconst{sri{\isacharunderscore}{\kern0pt}host{\isachardot}{\kern0pt}sri{\isacharunderscore}{\kern0pt}derives}\ \isavar{E}\ \isavar{ar}\ \isavar{ante}\ \isavar{X}\ {\isacharparenleft}{\kern0pt}{\isasymlambda}{\isacharunderscore}{\kern0pt}\ {\isacharunderscore}{\kern0pt}{\isachardot}{\kern0pt}\ {\isacharbrackleft}{\kern0pt}{\isacharbrackright}{\kern0pt}{\isacharparenright}{\kern0pt}\ \isavar{P}\ \isavar{{\isasymGamma}}\ \isavar{c}\ {\isacharequal}{\kern0pt}\ {\isacharparenleft}{\kern0pt}\isavar{P}\ {\isasymD}{\isasymlbrakk}\isavar{{\isasymGamma}}\ {\isasymturnstile}\ \isavar{c}{\isasymrbrakk}\ {\isasymor}\ \isaconst{sri{\isacharunderscore}{\kern0pt}tab{\isachardot}{\kern0pt}sri{\isacharunderscore}{\kern0pt}wrows}\ \isavar{E}\ \isavar{P}\ \isavar{{\isasymGamma}}\ \isavar{c}\ {\isasymor}\ \isaconst{sri{\isacharunderscore}{\kern0pt}tab{\isachardot}{\kern0pt}sri{\isacharunderscore}{\kern0pt}nind}\ \isavar{E}\ \isavar{P}\ \isavar{{\isasymGamma}}\ \isavar{c}\ {\isasymor}\ \isaconst{sri{\isacharunderscore}{\kern0pt}tab{\isachardot}{\kern0pt}sri{\isacharunderscore}{\kern0pt}I}\ \isavar{E}\ \isavar{ar}\ \isavar{ante}\ \isavar{P}\ \isavar{{\isasymGamma}}\ \isavar{c}\ {\isasymor}\ \isaconst{sri{\isacharunderscore}{\kern0pt}tab{\isachardot}{\kern0pt}sri{\isacharunderscore}{\kern0pt}E}\ \isavar{E}\ \isavar{ar}\ \isavar{ante}\ \isavar{P}\ \isavar{{\isasymGamma}}\ \isavar{c}\ {\isasymor}\ \isavar{X}\ \isavar{P}\ \isavar{{\isasymGamma}}\ \isavar{c}{\isacharparenright}{\kern0pt}}%
}%
\SNIP{Hybrids-Paper-Statements:thm:sri-dx-step+1-0}{%
\isakeywordONE{thm}\isamarkupfalse%
\ sri{\isacharunderscore}{\kern0pt}dx{\isacharunderscore}{\kern0pt}step%
\isanewline%
}%
\SNIP{Hybrids-Paper-Statements:thm:sri-dx-step+1-1}{%
\isa{{\isasymlbrakk}\isaconst{sri{\isacharunderscore}{\kern0pt}host{\isadigit{0}}}\ \isavar{slt}\ \isavar{sR}\ \isavar{E}\ \isavar{ar}\ \isavar{lv}\ \isavar{ante}\ \isavar{X}{\isacharsemicolon}{\kern0pt}\ \isaconst{prf{\isacharunderscore}{\kern0pt}derives{\isachardot}{\kern0pt}valid}\ {\isacharparenleft}{\kern0pt}\isaconst{sri{\isacharunderscore}{\kern0pt}host{\isachardot}{\kern0pt}sri{\isacharunderscore}{\kern0pt}derives}\ \isavar{E}\ \isavar{ar}\ \isavar{ante}\ \isavar{X}\ {\isacharparenleft}{\kern0pt}{\isasymlambda}{\isacharunderscore}{\kern0pt}\ {\isacharunderscore}{\kern0pt}{\isachardot}{\kern0pt}\ {\isacharbrackleft}{\kern0pt}{\isacharbrackright}{\kern0pt}{\isacharparenright}{\kern0pt}{\isacharparenright}{\kern0pt}\ \isavar{P{\isacharprime}{\kern0pt}}{\isacharsemicolon}{\kern0pt}\ \isaconst{sri{\isacharunderscore}{\kern0pt}host{\isachardot}{\kern0pt}sri{\isacharunderscore}{\kern0pt}dx}\ \isavar{E}\ \isavar{P{\isacharprime}{\kern0pt}}\ \isavar{H}\ \isavar{c}{\isacharsemicolon}{\kern0pt}\ {\isasymAnd}\isabound{H}\ \isabound{c}{\isachardot}{\kern0pt}\ {\isasymlbrakk}\isavar{P{\isacharprime}{\kern0pt}}\ {\isasymC}{\isasymlbrakk}\isabound{H}\ {\isasymturnstile}\ \isabound{c}{\isasymrbrakk}{\isacharsemicolon}{\kern0pt}\ \isaconst{wfcW}\ {\isacharparenleft}{\kern0pt}\isaconst{wftx}\ \isavar{E}{\isacharparenright}{\kern0pt}\ \isabound{H}{\isasymrbrakk}\ {\isasymLongrightarrow}\ \isaconst{sri{\isacharunderscore}{\kern0pt}host{\isachardot}{\kern0pt}sri{\isacharunderscore}{\kern0pt}owsjt}\ \isavar{slt}\ \isavar{E}\ \isavar{ar}\ \isavar{lv}\ \isavar{ante}\ \isavar{X}\ {\isacharparenleft}{\kern0pt}{\isasymlambda}{\isacharunderscore}{\kern0pt}\ {\isacharunderscore}{\kern0pt}{\isachardot}{\kern0pt}\ {\isacharbrackleft}{\kern0pt}{\isacharbrackright}{\kern0pt}{\isacharparenright}{\kern0pt}\ \isabound{H}\ \isabound{c}{\isacharsemicolon}{\kern0pt}\ \isaconst{wfcW}\ {\isacharparenleft}{\kern0pt}\isaconst{wftx}\ \isavar{E}{\isacharparenright}{\kern0pt}\ \isavar{H}{\isasymrbrakk}\ {\isasymLongrightarrow}\ \isaconst{sri{\isacharunderscore}{\kern0pt}host{\isachardot}{\kern0pt}sri{\isacharunderscore}{\kern0pt}owsjt}\ \isavar{slt}\ \isavar{E}\ \isavar{ar}\ \isavar{lv}\ \isavar{ante}\ \isavar{X}\ {\isacharparenleft}{\kern0pt}{\isasymlambda}{\isacharunderscore}{\kern0pt}\ {\isacharunderscore}{\kern0pt}{\isachardot}{\kern0pt}\ {\isacharbrackleft}{\kern0pt}{\isacharbrackright}{\kern0pt}{\isacharparenright}{\kern0pt}\ \isavar{H}\ \isavar{c}}%
}%
\SNIP{Hybrids-Paper-Statements:thm:sri-hrel-IE+1-0}{%
\isakeywordONE{thm}\isamarkupfalse%
\ sri{\isacharunderscore}{\kern0pt}hrel{\isacharunderscore}{\kern0pt}IE%
\isanewline%
}%
\SNIP{Hybrids-Paper-Statements:thm:sri-hrel-IE+1-1}{%
\isa{{\isasymlbrakk}\isaconst{sri{\isacharunderscore}{\kern0pt}host{\isadigit{0}}}\ \isavar{slt}\ \isavar{sR}\ \isavar{E}\ \isavar{ar}\ \isavar{lv}\ \isavar{ante}\ \isavar{X}{\isacharsemicolon}{\kern0pt}\ \isaconst{sri{\isacharunderscore}{\kern0pt}host{\isadigit{0}}{\isachardot}{\kern0pt}sri{\isacharunderscore}{\kern0pt}hrel}\ \isavar{E}\ \isavar{ar}\ \isavar{lv}\ \isavar{ante}\ \isavar{X}\ \isavar{L}\ \isavar{Kp}\ {\isacharparenleft}{\kern0pt}\isaconst{rkhI}\ \isavar{k}\ \isavar{ts}{\isacharparenright}{\kern0pt}\ \isavar{w{\isacharprime}{\kern0pt}}{\isacharsemicolon}{\kern0pt}\ {\isasymAnd}\isabound{ts{\isacharprime}{\kern0pt}}{\isachardot}{\kern0pt}\ {\isasymlbrakk}\isavar{w{\isacharprime}{\kern0pt}}\ {\isacharequal}{\kern0pt}\ \isaconst{rkhI}\ \isavar{k}\ \isabound{ts{\isacharprime}{\kern0pt}}{\isacharsemicolon}{\kern0pt}\ \isaconst{list{\isacharunderscore}{\kern0pt}all{\isadigit{2}}}\ {\isacharparenleft}{\kern0pt}\isaconst{sri{\isacharunderscore}{\kern0pt}host{\isachardot}{\kern0pt}sri{\isacharunderscore}{\kern0pt}vcrd}\ \isavar{E}\ \isavar{ar}\ \isavar{lv}\ \isavar{ante}\ \isavar{X}\ {\isacharparenleft}{\kern0pt}{\isasymlambda}{\isacharunderscore}{\kern0pt}\ {\isacharunderscore}{\kern0pt}{\isachardot}{\kern0pt}\ {\isacharbrackleft}{\kern0pt}{\isacharbrackright}{\kern0pt}{\isacharparenright}{\kern0pt}\ \isavar{L}\ \isavar{Kp}\ {\isadigit{0}}{\isacharparenright}{\kern0pt}\ \isavar{ts}\ \isabound{ts{\isacharprime}{\kern0pt}}{\isasymrbrakk}\ {\isasymLongrightarrow}\ \isavar{thesis}{\isasymrbrakk}\ {\isasymLongrightarrow}\ \isavar{thesis}}%
}%
\SNIP{Hybrids-Paper-Statements:thm:sri-list-choice+1-0}{%
\isakeywordONE{thm}\isamarkupfalse%
\ sri{\isacharunderscore}{\kern0pt}list{\isacharunderscore}{\kern0pt}choice%
\isanewline%
}%
\SNIP{Hybrids-Paper-Statements:thm:sri-list-choice+1-1}{%
\isa{{\isasymlbrakk}\isaconst{sri{\isacharunderscore}{\kern0pt}host{\isadigit{0}}}\ \isavar{slt}\ \isavar{sR}\ \isavar{E}\ \isavar{ar}\ \isavar{lv}\ \isavar{ante}\ \isavar{X}{\isacharsemicolon}{\kern0pt}\ {\isasymforall}\isabound{t}{\isasymin}\isaconst{set}\ \isavar{ts}{\isachardot}{\kern0pt}\ {\isasymexists}\isabound{n}{\isachardot}{\kern0pt}\ \isavar{Q}\ \isabound{t}\ \isabound{n}{\isasymrbrakk}\ {\isasymLongrightarrow}\ {\isasymexists}\isabound{ns}{\isachardot}{\kern0pt}\ \isaconst{list{\isacharunderscore}{\kern0pt}all{\isadigit{2}}}\ \isavar{Q}\ \isavar{ts}\ \isabound{ns}}%
}%
\SNIP{Hybrids-Paper-Statements:thm:sri-slot-vals+1-0}{%
\isakeywordONE{thm}\isamarkupfalse%
\ sri{\isacharunderscore}{\kern0pt}slot{\isacharunderscore}{\kern0pt}vals%
\isanewline%
}%
\SNIP{Hybrids-Paper-Statements:thm:sri-slot-vals+1-1}{%
\isa{{\isasymlbrakk}\isaconst{sri{\isacharunderscore}{\kern0pt}host{\isadigit{0}}}\ \isavar{slt}\ \isavar{sR}\ \isavar{E}\ \isavar{ar}\ \isavar{lv}\ \isavar{ante}\ \isavar{X}{\isacharsemicolon}{\kern0pt}\ {\isasymforall}\isabound{t}{\isasymin}\isaconst{set}\ \isavar{ts}{\isachardot}{\kern0pt}\ \isaconst{sri{\isacharunderscore}{\kern0pt}host{\isachardot}{\kern0pt}sri{\isacharunderscore}{\kern0pt}owsjt}\ \isavar{slt}\ \isavar{E}\ \isavar{ar}\ \isavar{lv}\ \isavar{ante}\ \isavar{X}\ {\isacharparenleft}{\kern0pt}{\isasymlambda}{\isacharunderscore}{\kern0pt}\ {\isacharunderscore}{\kern0pt}{\isachardot}{\kern0pt}\ {\isacharbrackleft}{\kern0pt}{\isacharbrackright}{\kern0pt}{\isacharparenright}{\kern0pt}\ \isavar{{\isasymGamma}}\ {\isacharparenleft}{\kern0pt}\isabound{t}\ \isactrlbold N{\isacharparenright}{\kern0pt}{\isacharsemicolon}{\kern0pt}\ \isaconst{sri{\isacharunderscore}{\kern0pt}host{\isachardot}{\kern0pt}sri{\isacharunderscore}{\kern0pt}ws}\ \isavar{E}\ \isavar{{\isasymsigma}}{\isacharsemicolon}{\kern0pt}\ \isaconst{sri{\isacharunderscore}{\kern0pt}host{\isachardot}{\kern0pt}sri{\isacharunderscore}{\kern0pt}whsat}\ \isavar{slt}\ \isavar{E}\ \isavar{ar}\ \isavar{lv}\ \isavar{ante}\ \isavar{X}\ {\isacharparenleft}{\kern0pt}{\isasymlambda}{\isacharunderscore}{\kern0pt}\ {\isacharunderscore}{\kern0pt}{\isachardot}{\kern0pt}\ {\isacharbrackleft}{\kern0pt}{\isacharbrackright}{\kern0pt}{\isacharparenright}{\kern0pt}\ \isavar{{\isasymsigma}}\ \isavar{{\isasymGamma}}{\isasymrbrakk}\ {\isasymLongrightarrow}\ {\isasymexists}\isabound{ns}{\isachardot}{\kern0pt}\ \isaconst{list{\isacharunderscore}{\kern0pt}all{\isadigit{2}}}\ {\isacharparenleft}{\kern0pt}{\isasymlambda}\isabound{t}\ \isabound{n}{\isachardot}{\kern0pt}\ {\isasymexists}\isabound{s}{\isachardot}{\kern0pt}\ \isaconst{sri{\isacharunderscore}{\kern0pt}host{\isachardot}{\kern0pt}rko}\ \isavar{E}\ \isavar{ar}\ \isavar{lv}\ \isavar{ante}\ \isavar{X}\ {\isacharparenleft}{\kern0pt}{\isasymlambda}{\isacharunderscore}{\kern0pt}\ {\isacharunderscore}{\kern0pt}{\isachardot}{\kern0pt}\ {\isacharbrackleft}{\kern0pt}{\isacharbrackright}{\kern0pt}{\isacharparenright}{\kern0pt}\ {\isacharparenleft}{\kern0pt}\isaconst{sri{\isacharunderscore}{\kern0pt}host{\isachardot}{\kern0pt}sri{\isacharunderscore}{\kern0pt}L}\ \isavar{slt}\ \isavar{E}\ \isavar{ar}\ \isavar{lv}\ \isavar{ante}\ \isavar{X}\ {\isacharparenleft}{\kern0pt}{\isasymlambda}{\isacharunderscore}{\kern0pt}\ {\isacharunderscore}{\kern0pt}{\isachardot}{\kern0pt}\ {\isacharbrackleft}{\kern0pt}{\isacharbrackright}{\kern0pt}{\isacharparenright}{\kern0pt}{\isacharparenright}{\kern0pt}\ {\isacharparenleft}{\kern0pt}{\isasymlambda}{\isacharunderscore}{\kern0pt}{\isachardot}{\kern0pt}\ \isaconst{True}{\isacharparenright}{\kern0pt}\ \isabound{s}\ \isabound{t}\ \isabound{n}{\isacharparenright}{\kern0pt}\ {\isacharparenleft}{\kern0pt}\isaconst{map}\ {\isacharparenleft}{\kern0pt}{\isacharparenleft}{\kern0pt}{\isasymdownharpoonleft}{\isacharparenright}{\kern0pt}\ \isavar{{\isasymsigma}}{\isacharparenright}{\kern0pt}\ \isavar{ts}{\isacharparenright}{\kern0pt}\ \isabound{ns}}%
}%
\SNIP{Hybrids-Paper-Statements:thm:sri-vcr-swap+1-0}{%
\isakeywordONE{thm}\isamarkupfalse%
\ sri{\isacharunderscore}{\kern0pt}vcr{\isacharunderscore}{\kern0pt}swap%
\isanewline%
}%
\SNIP{Hybrids-Paper-Statements:thm:sri-vcr-swap+1-1}{%
\isa{{\isasymlbrakk}\isaconst{sri{\isacharunderscore}{\kern0pt}host{\isadigit{0}}}\ \isavar{slt}\ \isavar{sR}\ \isavar{E}\ \isavar{ar}\ \isavar{lv}\ \isavar{ante}\ \isavar{X}{\isacharsemicolon}{\kern0pt}\ \isaconst{sri{\isacharunderscore}{\kern0pt}host{\isachardot}{\kern0pt}rko}\ \isavar{E}\ \isavar{ar}\ \isavar{lv}\ \isavar{ante}\ \isavar{X}\ {\isacharparenleft}{\kern0pt}{\isasymlambda}{\isacharunderscore}{\kern0pt}\ {\isacharunderscore}{\kern0pt}{\isachardot}{\kern0pt}\ {\isacharbrackleft}{\kern0pt}{\isacharbrackright}{\kern0pt}{\isacharparenright}{\kern0pt}\ \isavar{L}\ \isavar{Kp}\ \isavar{sx}\ \isavar{Xs}\ \isavar{n}{\isacharsemicolon}{\kern0pt}\ \isaconst{sri{\isacharunderscore}{\kern0pt}host{\isachardot}{\kern0pt}rko}\ \isavar{E}\ \isavar{ar}\ \isavar{lv}\ \isavar{ante}\ \isavar{X}\ {\isacharparenleft}{\kern0pt}{\isasymlambda}{\isacharunderscore}{\kern0pt}\ {\isacharunderscore}{\kern0pt}{\isachardot}{\kern0pt}\ {\isacharbrackleft}{\kern0pt}{\isacharbrackright}{\kern0pt}{\isacharparenright}{\kern0pt}\ \isavar{L}\ \isavar{Kp}\ \isavar{sy}\ \isavar{Ys}\ \isavar{n}{\isacharsemicolon}{\kern0pt}\ \isaconst{wftx}\ \isavar{E}\ \isavar{Xs}{\isacharsemicolon}{\kern0pt}\ \isaconst{wftx}\ \isavar{E}\ \isavar{Ys}{\isasymrbrakk}\ {\isasymLongrightarrow}\ \isaconst{sri{\isacharunderscore}{\kern0pt}host{\isachardot}{\kern0pt}sri{\isacharunderscore}{\kern0pt}vcrd}\ \isavar{E}\ \isavar{ar}\ \isavar{lv}\ \isavar{ante}\ \isavar{X}\ {\isacharparenleft}{\kern0pt}{\isasymlambda}{\isacharunderscore}{\kern0pt}\ {\isacharunderscore}{\kern0pt}{\isachardot}{\kern0pt}\ {\isacharbrackleft}{\kern0pt}{\isacharbrackright}{\kern0pt}{\isacharparenright}{\kern0pt}\ \isavar{L}\ \isavar{Kp}\ {\isadigit{0}}\ \isavar{Xs}\ \isavar{Ys}}%
}%
\SNIP{Hybrids-Paper-Statements:thm:sri-vcr-transport+1-0}{%
\isakeywordONE{thm}\isamarkupfalse%
\ sri{\isacharunderscore}{\kern0pt}vcr{\isacharunderscore}{\kern0pt}transport%
\isanewline%
}%
\SNIP{Hybrids-Paper-Statements:thm:sri-vcr-transport+1-1}{%
\isa{{\isasymlbrakk}\isaconst{sri{\isacharunderscore}{\kern0pt}host{\isadigit{0}}}\ \isavar{slt}\ \isavar{sR}\ \isavar{E}\ \isavar{ar}\ \isavar{lv}\ \isavar{ante}\ \isavar{X}{\isacharsemicolon}{\kern0pt}\ \isaconst{sri{\isacharunderscore}{\kern0pt}host{\isachardot}{\kern0pt}sri{\isacharunderscore}{\kern0pt}vcrd}\ \isavar{E}\ \isavar{ar}\ \isavar{lv}\ \isavar{ante}\ \isavar{X}\ {\isacharparenleft}{\kern0pt}{\isasymlambda}{\isacharunderscore}{\kern0pt}\ {\isacharunderscore}{\kern0pt}{\isachardot}{\kern0pt}\ {\isacharbrackleft}{\kern0pt}{\isacharbrackright}{\kern0pt}{\isacharparenright}{\kern0pt}\ \isavar{L}\ \isavar{Kp}\ {\isadigit{0}}\ \isavar{A}\ \isavar{B}{\isacharsemicolon}{\kern0pt}\ \isaconst{prf{\isacharunderscore}{\kern0pt}derives{\isachardot}{\kern0pt}entails}\ {\isacharparenleft}{\kern0pt}\isaconst{sri{\isacharunderscore}{\kern0pt}host{\isachardot}{\kern0pt}sri{\isacharunderscore}{\kern0pt}derives}\ \isavar{E}\ \isavar{ar}\ \isavar{ante}\ \isavar{X}\ {\isacharparenleft}{\kern0pt}{\isasymlambda}{\isacharunderscore}{\kern0pt}\ {\isacharunderscore}{\kern0pt}{\isachardot}{\kern0pt}\ {\isacharbrackleft}{\kern0pt}{\isacharbrackright}{\kern0pt}{\isacharparenright}{\kern0pt}{\isacharparenright}{\kern0pt}\ \isavar{{\isasymGamma}}\ \isavar{A}{\isasymrbrakk}\ {\isasymLongrightarrow}\ \isaconst{prf{\isacharunderscore}{\kern0pt}derives{\isachardot}{\kern0pt}entails}\ {\isacharparenleft}{\kern0pt}\isaconst{sri{\isacharunderscore}{\kern0pt}host{\isachardot}{\kern0pt}sri{\isacharunderscore}{\kern0pt}derives}\ \isavar{E}\ \isavar{ar}\ \isavar{ante}\ \isavar{X}\ {\isacharparenleft}{\kern0pt}{\isasymlambda}{\isacharunderscore}{\kern0pt}\ {\isacharunderscore}{\kern0pt}{\isachardot}{\kern0pt}\ {\isacharbrackleft}{\kern0pt}{\isacharbrackright}{\kern0pt}{\isacharparenright}{\kern0pt}{\isacharparenright}{\kern0pt}\ \isavar{{\isasymGamma}}\ \isavar{B}}%
}%
\SNIP{Hybrids-Paper-Statements:thm:sri-vcrs-transport+1-0}{%
\isakeywordONE{thm}\isamarkupfalse%
\ sri{\isacharunderscore}{\kern0pt}vcrs{\isacharunderscore}{\kern0pt}transport%
\isanewline%
}%
\SNIP{Hybrids-Paper-Statements:thm:sri-vcrs-transport+1-1}{%
\isa{{\isasymlbrakk}\isaconst{sri{\isacharunderscore}{\kern0pt}host{\isadigit{0}}}\ \isavar{slt}\ \isavar{sR}\ \isavar{E}\ \isavar{ar}\ \isavar{lv}\ \isavar{ante}\ \isavar{X}{\isacharsemicolon}{\kern0pt}\ \isaconst{sri{\isacharunderscore}{\kern0pt}host{\isachardot}{\kern0pt}sri{\isacharunderscore}{\kern0pt}vcrsd}\ \isavar{E}\ \isavar{ar}\ \isavar{lv}\ \isavar{ante}\ \isavar{X}\ {\isacharparenleft}{\kern0pt}{\isasymlambda}{\isacharunderscore}{\kern0pt}\ {\isacharunderscore}{\kern0pt}{\isachardot}{\kern0pt}\ {\isacharbrackleft}{\kern0pt}{\isacharbrackright}{\kern0pt}{\isacharparenright}{\kern0pt}\ \isavar{L}\ \isavar{Kp}\ {\isadigit{0}}\ \isavar{A}\ \isavar{B}{\isacharsemicolon}{\kern0pt}\ \isaconst{prf{\isacharunderscore}{\kern0pt}derives{\isachardot}{\kern0pt}entails}\ {\isacharparenleft}{\kern0pt}\isaconst{sri{\isacharunderscore}{\kern0pt}host{\isachardot}{\kern0pt}sri{\isacharunderscore}{\kern0pt}derives}\ \isavar{E}\ \isavar{ar}\ \isavar{ante}\ \isavar{X}\ {\isacharparenleft}{\kern0pt}{\isasymlambda}{\isacharunderscore}{\kern0pt}\ {\isacharunderscore}{\kern0pt}{\isachardot}{\kern0pt}\ {\isacharbrackleft}{\kern0pt}{\isacharbrackright}{\kern0pt}{\isacharparenright}{\kern0pt}{\isacharparenright}{\kern0pt}\ \isavar{{\isasymGamma}}\ \isavar{A}{\isasymrbrakk}\ {\isasymLongrightarrow}\ \isaconst{prf{\isacharunderscore}{\kern0pt}derives{\isachardot}{\kern0pt}entails}\ {\isacharparenleft}{\kern0pt}\isaconst{sri{\isacharunderscore}{\kern0pt}host{\isachardot}{\kern0pt}sri{\isacharunderscore}{\kern0pt}derives}\ \isavar{E}\ \isavar{ar}\ \isavar{ante}\ \isavar{X}\ {\isacharparenleft}{\kern0pt}{\isasymlambda}{\isacharunderscore}{\kern0pt}\ {\isacharunderscore}{\kern0pt}{\isachardot}{\kern0pt}\ {\isacharbrackleft}{\kern0pt}{\isacharbrackright}{\kern0pt}{\isacharparenright}{\kern0pt}{\isacharparenright}{\kern0pt}\ \isavar{{\isasymGamma}}\ \isavar{B}}%
}%
\SNIP{Hybrids-Paper-Statements:thm:sri-validU-iff+1-0}{%
\isakeywordONE{thm}\isamarkupfalse%
\ sri{\isacharunderscore}{\kern0pt}validU{\isacharunderscore}{\kern0pt}iff%
\isanewline%
}%
\SNIP{Hybrids-Paper-Statements:thm:sri-validU-iff+1-1}{%
\isa{\isaconst{sri{\isacharunderscore}{\kern0pt}host{\isadigit{0}}}\ \isavar{slt}\ \isavar{sR}\ \isavar{E}\ \isavar{ar}\ \isavar{lv}\ \isavar{ante}\ \isavar{X}\ {\isasymLongrightarrow}\ \isaconst{prf{\isacharunderscore}{\kern0pt}derives{\isachardot}{\kern0pt}valid}\ {\isacharparenleft}{\kern0pt}\isaconst{sri{\isacharunderscore}{\kern0pt}host{\isadigit{0}}{\isachardot}{\kern0pt}sri{\isacharunderscore}{\kern0pt}derivesU}\ \isavar{E}\ \isavar{ar}\ \isavar{ante}\ \isavar{X}{\isacharparenright}{\kern0pt}\ \isavar{P}\ {\isacharequal}{\kern0pt}\ \isaconst{prf{\isacharunderscore}{\kern0pt}derives{\isachardot}{\kern0pt}valid}\ {\isacharparenleft}{\kern0pt}\isaconst{sri{\isacharunderscore}{\kern0pt}host{\isachardot}{\kern0pt}sri{\isacharunderscore}{\kern0pt}derives}\ \isavar{E}\ \isavar{ar}\ \isavar{ante}\ \isavar{X}\ {\isacharparenleft}{\kern0pt}{\isasymlambda}{\isacharunderscore}{\kern0pt}\ {\isacharunderscore}{\kern0pt}{\isachardot}{\kern0pt}\ {\isacharbrackleft}{\kern0pt}{\isacharbrackright}{\kern0pt}{\isacharparenright}{\kern0pt}{\isacharparenright}{\kern0pt}\ \isavar{P}}%
}%
\SNIP{Hybrids-Paper-Statements:thm:sri-entailsU-iff+1-0}{%
\isakeywordONE{thm}\isamarkupfalse%
\ sri{\isacharunderscore}{\kern0pt}entailsU{\isacharunderscore}{\kern0pt}iff%
\isanewline%
}%
\SNIP{Hybrids-Paper-Statements:thm:sri-entailsU-iff+1-1}{%
\isa{\isaconst{sri{\isacharunderscore}{\kern0pt}host{\isadigit{0}}}\ \isavar{slt}\ \isavar{sR}\ \isavar{E}\ \isavar{ar}\ \isavar{lv}\ \isavar{ante}\ \isavar{X}\ {\isasymLongrightarrow}\ \isaconst{prf{\isacharunderscore}{\kern0pt}derives{\isachardot}{\kern0pt}entails}\ {\isacharparenleft}{\kern0pt}\isaconst{sri{\isacharunderscore}{\kern0pt}host{\isadigit{0}}{\isachardot}{\kern0pt}sri{\isacharunderscore}{\kern0pt}derivesU}\ \isavar{E}\ \isavar{ar}\ \isavar{ante}\ \isavar{X}{\isacharparenright}{\kern0pt}\ \isavar{{\isasymGamma}}\ \isavar{c}\ {\isacharequal}{\kern0pt}\ \isaconst{prf{\isacharunderscore}{\kern0pt}derives{\isachardot}{\kern0pt}entails}\ {\isacharparenleft}{\kern0pt}\isaconst{sri{\isacharunderscore}{\kern0pt}host{\isachardot}{\kern0pt}sri{\isacharunderscore}{\kern0pt}derives}\ \isavar{E}\ \isavar{ar}\ \isavar{ante}\ \isavar{X}\ {\isacharparenleft}{\kern0pt}{\isasymlambda}{\isacharunderscore}{\kern0pt}\ {\isacharunderscore}{\kern0pt}{\isachardot}{\kern0pt}\ {\isacharbrackleft}{\kern0pt}{\isacharbrackright}{\kern0pt}{\isacharparenright}{\kern0pt}{\isacharparenright}{\kern0pt}\ \isavar{{\isasymGamma}}\ \isavar{c}}%
}%
\SNIP{Hybrids-Paper-Statements:thm:sri-provesU-iff+1-0}{%
\isakeywordONE{thm}\isamarkupfalse%
\ sri{\isacharunderscore}{\kern0pt}provesU{\isacharunderscore}{\kern0pt}iff%
\isanewline%
}%
\SNIP{Hybrids-Paper-Statements:thm:sri-provesU-iff+1-1}{%
\isa{\isaconst{sri{\isacharunderscore}{\kern0pt}host{\isadigit{0}}}\ \isavar{slt}\ \isavar{sR}\ \isavar{E}\ \isavar{ar}\ \isavar{lv}\ \isavar{ante}\ \isavar{X}\ {\isasymLongrightarrow}\ \isaconst{prf{\isacharunderscore}{\kern0pt}derives{\isachardot}{\kern0pt}proves}\ {\isacharparenleft}{\kern0pt}\isaconst{sri{\isacharunderscore}{\kern0pt}host{\isadigit{0}}{\isachardot}{\kern0pt}sri{\isacharunderscore}{\kern0pt}derivesU}\ \isavar{E}\ \isavar{ar}\ \isavar{ante}\ \isavar{X}{\isacharparenright}{\kern0pt}\ \isavar{P}\ \isavar{{\isasymGamma}}\ \isavar{c}\ {\isacharequal}{\kern0pt}\ \isaconst{prf{\isacharunderscore}{\kern0pt}derives{\isachardot}{\kern0pt}proves}\ {\isacharparenleft}{\kern0pt}\isaconst{sri{\isacharunderscore}{\kern0pt}host{\isachardot}{\kern0pt}sri{\isacharunderscore}{\kern0pt}derives}\ \isavar{E}\ \isavar{ar}\ \isavar{ante}\ \isavar{X}\ {\isacharparenleft}{\kern0pt}{\isasymlambda}{\isacharunderscore}{\kern0pt}\ {\isacharunderscore}{\kern0pt}{\isachardot}{\kern0pt}\ {\isacharbrackleft}{\kern0pt}{\isacharbrackright}{\kern0pt}{\isacharparenright}{\kern0pt}{\isacharparenright}{\kern0pt}\ \isavar{P}\ \isavar{{\isasymGamma}}\ \isavar{c}}%
}%
\SNIP{Hybrids-Paper-Statements:context:sri-tab-rev+5-0}{%
\isakeywordONE{context}\isamarkupfalse%
\ sri{\isacharunderscore}{\kern0pt}tab{\isacharunderscore}{\kern0pt}rev%
}%
\SNIP{Hybrids-Paper-Statements:thm:rkr-ouniv-sound+1-0}{%
\isakeywordONE{thm}\isamarkupfalse%
\ rkr{\isacharunderscore}{\kern0pt}ouniv{\isacharunderscore}{\kern0pt}sound%
\isanewline%
}%
\SNIP{Hybrids-Paper-Statements:thm:rkr-ouniv-sound+1-1}{%
\isa{{\isasymlbrakk}\isaconst{sri{\isacharunderscore}{\kern0pt}tab{\isacharunderscore}{\kern0pt}rev}\ \isavar{slt}\ \isavar{sR}\ \isavar{E}\ \isavar{ar}\ \isavar{lv}\ \isavar{ante}\ \isavar{arC}\ \isavar{anteC}{\isacharsemicolon}{\kern0pt}\ \isaconst{prf{\isacharunderscore}{\kern0pt}derives{\isachardot}{\kern0pt}entails}\ {\isacharparenleft}{\kern0pt}\isaconst{sri{\isacharunderscore}{\kern0pt}host{\isachardot}{\kern0pt}sri{\isacharunderscore}{\kern0pt}derives}\ \isavar{E}\ \isavar{ar}\ \isavar{ante}\ \isaconst{sri{\isacharunderscore}{\kern0pt}noX}\ {\isacharparenleft}{\kern0pt}{\isasymlambda}{\isacharunderscore}{\kern0pt}\ {\isacharunderscore}{\kern0pt}{\isachardot}{\kern0pt}\ {\isacharbrackleft}{\kern0pt}{\isacharbrackright}{\kern0pt}{\isacharparenright}{\kern0pt}{\isacharparenright}{\kern0pt}\ {\isasymemptyset}\ {\isacharparenleft}{\kern0pt}\isaconst{ouniv}\ \isavar{x}{\isacharparenright}{\kern0pt}{\isasymrbrakk}\ {\isasymLongrightarrow}\ \isavar{x}\ {\isasymin}\ {\isacharminus}{\kern0pt}\ \isaconst{diagK}}%
}%
\SNIP{Hybrids-Paper-Statements:thm:rkr-sound+1-0}{%
\isakeywordONE{thm}\isamarkupfalse%
\ rkr{\isacharunderscore}{\kern0pt}sound%
\isanewline%
}%
\SNIP{Hybrids-Paper-Statements:thm:rkr-sound+1-1}{%
\isa{\isaconst{sri{\isacharunderscore}{\kern0pt}tab{\isacharunderscore}{\kern0pt}rev}\ \isavar{slt}\ \isavar{sR}\ \isavar{E}\ \isavar{ar}\ \isavar{lv}\ \isavar{ante}\ \isavar{arC}\ \isavar{anteC}\ {\isasymLongrightarrow}\ \isaconst{sri{\isacharunderscore}{\kern0pt}sound}\ \isavar{slt}\ \isavar{sR}\ \isavar{E}\ \isavar{ar}\ \isavar{lv}\ \isavar{ante}\ \isaconst{sri{\isacharunderscore}{\kern0pt}noX}}%
}%
\SNIP{Hybrids-Paper-Statements:thm:sgm-gfix-pg+1-0}{%
\isakeywordONE{thm}\isamarkupfalse%
\ sgm{\isacharunderscore}{\kern0pt}gfix{\isacharunderscore}{\kern0pt}pg%
\isanewline%
}%
\SNIP{Hybrids-Paper-Statements:thm:sgm-gfix-pg+1-1}{%
\isa{\isaconst{sri{\isacharunderscore}{\kern0pt}tab{\isacharunderscore}{\kern0pt}rev}\ \isavar{slt}\ \isavar{sR}\ \isavar{E}\ \isavar{ar}\ \isavar{lv}\ \isavar{ante}\ \isavar{arC}\ \isavar{anteC}\ {\isasymLongrightarrow}\ \isaconst{sgm{\isacharunderscore}{\kern0pt}pg}\ \isavar{slt}\ \isavar{sR}\ \isavar{E}\ \isavar{ar}\ \isavar{lv}\ \isavar{ante}\ {\isacharparenleft}{\kern0pt}\isaconst{sri{\isacharunderscore}{\kern0pt}tab{\isachardot}{\kern0pt}sgf{\isacharunderscore}{\kern0pt}gfix}\ \isavar{E}\ \isavar{ar}{\isacharparenright}{\kern0pt}}%
}%
\SNIP{Hybrids-Paper-Statements:context:sri-hostv0+1-0}{%
\isakeywordONE{context}\isamarkupfalse%
\ sri{\isacharunderscore}{\kern0pt}hostv{\isadigit{0}}%
}%
\SNIP{Hybrids-Paper-Statements:thm:sri-E-sound+1-0}{%
\isakeywordONE{thm}\isamarkupfalse%
\ sri{\isacharunderscore}{\kern0pt}E{\isacharunderscore}{\kern0pt}sound%
\isanewline%
}%
\SNIP{Hybrids-Paper-Statements:thm:sri-E-sound+1-1}{%
\isa{{\isasymlbrakk}\isaconst{sri{\isacharunderscore}{\kern0pt}hostv{\isadigit{0}}}\ \isavar{slt}\ \isavar{sR}\ \isavar{E}\ \isavar{ar}\ \isavar{lv}\ \isavar{ante}\ \isavar{X}{\isacharsemicolon}{\kern0pt}\ \isavar{k}\ {\isasymin}\ \isavar{E}{\isacharsemicolon}{\kern0pt}\ \isaconst{length}\ \isavar{ts}\ {\isacharequal}{\kern0pt}\ \isavar{ar}\ \isavar{k}{\isacharsemicolon}{\kern0pt}\ \isaconst{prf{\isacharunderscore}{\kern0pt}derives{\isachardot}{\kern0pt}entails}\ {\isacharparenleft}{\kern0pt}\isaconst{sri{\isacharunderscore}{\kern0pt}host{\isachardot}{\kern0pt}sri{\isacharunderscore}{\kern0pt}derives}\ \isavar{E}\ \isavar{ar}\ \isavar{ante}\ \isavar{X}\ {\isacharparenleft}{\kern0pt}{\isasymlambda}{\isacharunderscore}{\kern0pt}\ {\isacharunderscore}{\kern0pt}{\isachardot}{\kern0pt}\ {\isacharbrackleft}{\kern0pt}{\isacharbrackright}{\kern0pt}{\isacharparenright}{\kern0pt}{\isacharparenright}{\kern0pt}\ \isavar{{\isasymGamma}}\ {\isacharparenleft}{\kern0pt}\isaconst{sri{\isacharunderscore}{\kern0pt}F}\ \isavar{k}\ \isavar{ts}\ \isavar{b}{\isacharparenright}{\kern0pt}{\isacharsemicolon}{\kern0pt}\ \isaconst{sri{\isacharunderscore}{\kern0pt}host{\isachardot}{\kern0pt}sri{\isacharunderscore}{\kern0pt}owsjt}\ \isavar{slt}\ \isavar{E}\ \isavar{ar}\ \isavar{lv}\ \isavar{ante}\ \isavar{X}\ {\isacharparenleft}{\kern0pt}{\isasymlambda}{\isacharunderscore}{\kern0pt}\ {\isacharunderscore}{\kern0pt}{\isachardot}{\kern0pt}\ {\isacharbrackleft}{\kern0pt}{\isacharbrackright}{\kern0pt}{\isacharparenright}{\kern0pt}\ \isavar{{\isasymGamma}}\ {\isacharparenleft}{\kern0pt}\isaconst{sri{\isacharunderscore}{\kern0pt}F}\ \isavar{k}\ \isavar{ts}\ \isavar{b}{\isacharparenright}{\kern0pt}{\isacharsemicolon}{\kern0pt}\ \isaconst{sri{\isacharunderscore}{\kern0pt}host{\isachardot}{\kern0pt}sri{\isacharunderscore}{\kern0pt}owsjt}\ \isavar{slt}\ \isavar{E}\ \isavar{ar}\ \isavar{lv}\ \isavar{ante}\ \isavar{X}\ {\isacharparenleft}{\kern0pt}{\isasymlambda}{\isacharunderscore}{\kern0pt}\ {\isacharunderscore}{\kern0pt}{\isachardot}{\kern0pt}\ {\isacharbrackleft}{\kern0pt}{\isacharbrackright}{\kern0pt}{\isacharparenright}{\kern0pt}\ \isavar{{\isasymGamma}}\ {\isacharparenleft}{\kern0pt}\isavar{ante}\ \isavar{k}\ \isavar{ts}{\isacharparenright}{\kern0pt}{\isasymrbrakk}\ {\isasymLongrightarrow}\ \isaconst{sri{\isacharunderscore}{\kern0pt}host{\isachardot}{\kern0pt}sri{\isacharunderscore}{\kern0pt}owsjt}\ \isavar{slt}\ \isavar{E}\ \isavar{ar}\ \isavar{lv}\ \isavar{ante}\ \isavar{X}\ {\isacharparenleft}{\kern0pt}{\isasymlambda}{\isacharunderscore}{\kern0pt}\ {\isacharunderscore}{\kern0pt}{\isachardot}{\kern0pt}\ {\isacharbrackleft}{\kern0pt}{\isacharbrackright}{\kern0pt}{\isacharparenright}{\kern0pt}\ \isavar{{\isasymGamma}}\ \isavar{b}}%
}%
\SNIP{Hybrids-Paper-Statements:thm:sri-E-step+1-0}{%
\isakeywordONE{thm}\isamarkupfalse%
\ sri{\isacharunderscore}{\kern0pt}E{\isacharunderscore}{\kern0pt}step%
\isanewline%
}%
\SNIP{Hybrids-Paper-Statements:thm:sri-E-step+1-1}{%
\isa{{\isasymlbrakk}\isaconst{sri{\isacharunderscore}{\kern0pt}hostv{\isadigit{0}}}\ \isavar{slt}\ \isavar{sR}\ \isavar{E}\ \isavar{ar}\ \isavar{lv}\ \isavar{ante}\ \isavar{X}{\isacharsemicolon}{\kern0pt}\ \isaconst{prf{\isacharunderscore}{\kern0pt}derives{\isachardot}{\kern0pt}valid}\ {\isacharparenleft}{\kern0pt}\isaconst{sri{\isacharunderscore}{\kern0pt}host{\isachardot}{\kern0pt}sri{\isacharunderscore}{\kern0pt}derives}\ \isavar{E}\ \isavar{ar}\ \isavar{ante}\ \isavar{X}\ {\isacharparenleft}{\kern0pt}{\isasymlambda}{\isacharunderscore}{\kern0pt}\ {\isacharunderscore}{\kern0pt}{\isachardot}{\kern0pt}\ {\isacharbrackleft}{\kern0pt}{\isacharbrackright}{\kern0pt}{\isacharparenright}{\kern0pt}{\isacharparenright}{\kern0pt}\ \isavar{P{\isacharprime}{\kern0pt}}{\isacharsemicolon}{\kern0pt}\ \isaconst{sri{\isacharunderscore}{\kern0pt}tab{\isachardot}{\kern0pt}sri{\isacharunderscore}{\kern0pt}E}\ \isavar{E}\ \isavar{ar}\ \isavar{ante}\ \isavar{P{\isacharprime}{\kern0pt}}\ \isavar{H}\ \isavar{c}{\isacharsemicolon}{\kern0pt}\ {\isasymAnd}\isabound{H}\ \isabound{c}{\isachardot}{\kern0pt}\ {\isasymlbrakk}\isavar{P{\isacharprime}{\kern0pt}}\ {\isasymC}{\isasymlbrakk}\isabound{H}\ {\isasymturnstile}\ \isabound{c}{\isasymrbrakk}{\isacharsemicolon}{\kern0pt}\ \isaconst{wfcW}\ {\isacharparenleft}{\kern0pt}\isaconst{wftx}\ \isavar{E}{\isacharparenright}{\kern0pt}\ \isabound{H}{\isasymrbrakk}\ {\isasymLongrightarrow}\ \isaconst{sri{\isacharunderscore}{\kern0pt}host{\isachardot}{\kern0pt}sri{\isacharunderscore}{\kern0pt}owsjt}\ \isavar{slt}\ \isavar{E}\ \isavar{ar}\ \isavar{lv}\ \isavar{ante}\ \isavar{X}\ {\isacharparenleft}{\kern0pt}{\isasymlambda}{\isacharunderscore}{\kern0pt}\ {\isacharunderscore}{\kern0pt}{\isachardot}{\kern0pt}\ {\isacharbrackleft}{\kern0pt}{\isacharbrackright}{\kern0pt}{\isacharparenright}{\kern0pt}\ \isabound{H}\ \isabound{c}{\isacharsemicolon}{\kern0pt}\ \isaconst{wfcW}\ {\isacharparenleft}{\kern0pt}\isaconst{wftx}\ \isavar{E}{\isacharparenright}{\kern0pt}\ \isavar{H}{\isasymrbrakk}\ {\isasymLongrightarrow}\ \isaconst{sri{\isacharunderscore}{\kern0pt}host{\isachardot}{\kern0pt}sri{\isacharunderscore}{\kern0pt}owsjt}\ \isavar{slt}\ \isavar{E}\ \isavar{ar}\ \isavar{lv}\ \isavar{ante}\ \isavar{X}\ {\isacharparenleft}{\kern0pt}{\isasymlambda}{\isacharunderscore}{\kern0pt}\ {\isacharunderscore}{\kern0pt}{\isachardot}{\kern0pt}\ {\isacharbrackleft}{\kern0pt}{\isacharbrackright}{\kern0pt}{\isacharparenright}{\kern0pt}\ \isavar{H}\ \isavar{c}}%
}%
\SNIP{Hybrids-Paper-Statements:thm:sri-sound-iff-truths+1-0}{%
\isakeywordONE{thm}\isamarkupfalse%
\ sri{\isacharunderscore}{\kern0pt}sound{\isacharunderscore}{\kern0pt}iff{\isacharunderscore}{\kern0pt}truths%
\isanewline%
}%
\SNIP{Hybrids-Paper-Statements:thm:sri-sound-iff-truths+1-1}{%
\isa{\isaconst{sri{\isacharunderscore}{\kern0pt}hostv{\isadigit{0}}}\ \isavar{slt}\ \isavar{sR}\ \isavar{E}\ \isavar{ar}\ \isavar{lv}\ \isavar{ante}\ \isavar{X}\ {\isasymLongrightarrow}\ \isaconst{sri{\isacharunderscore}{\kern0pt}sound}\ \isavar{slt}\ \isavar{sR}\ \isavar{E}\ \isavar{ar}\ \isavar{lv}\ \isavar{ante}\ \isavar{X}\ {\isacharequal}{\kern0pt}\ {\isacharparenleft}{\kern0pt}{\isasymforall}\isabound{c}{\isachardot}{\kern0pt}\ \isaconst{wftx}\ \isavar{E}\ \isabound{c}\ {\isasymlongrightarrow}\ \isaconst{prf{\isacharunderscore}{\kern0pt}derives{\isachardot}{\kern0pt}entails}\ {\isacharparenleft}{\kern0pt}\isaconst{sri{\isacharunderscore}{\kern0pt}host{\isachardot}{\kern0pt}sri{\isacharunderscore}{\kern0pt}derives}\ \isavar{E}\ \isavar{ar}\ \isavar{ante}\ \isavar{X}\ {\isacharparenleft}{\kern0pt}{\isasymlambda}{\isacharunderscore}{\kern0pt}\ {\isacharunderscore}{\kern0pt}{\isachardot}{\kern0pt}\ {\isacharbrackleft}{\kern0pt}{\isacharbrackright}{\kern0pt}{\isacharparenright}{\kern0pt}{\isacharparenright}{\kern0pt}\ {\isasymemptyset}\ \isabound{c}\ {\isacharequal}{\kern0pt}\ {\isacharparenleft}{\kern0pt}{\isasymexists}\isabound{s}{\isachardot}{\kern0pt}\ \isaconst{sri{\isacharunderscore}{\kern0pt}host{\isachardot}{\kern0pt}rko}\ \isavar{E}\ \isavar{ar}\ \isavar{lv}\ \isavar{ante}\ \isavar{X}\ {\isacharparenleft}{\kern0pt}{\isasymlambda}{\isacharunderscore}{\kern0pt}\ {\isacharunderscore}{\kern0pt}{\isachardot}{\kern0pt}\ {\isacharbrackleft}{\kern0pt}{\isacharbrackright}{\kern0pt}{\isacharparenright}{\kern0pt}\ {\isacharparenleft}{\kern0pt}\isaconst{sri{\isacharunderscore}{\kern0pt}host{\isachardot}{\kern0pt}sri{\isacharunderscore}{\kern0pt}L}\ \isavar{slt}\ \isavar{E}\ \isavar{ar}\ \isavar{lv}\ \isavar{ante}\ \isavar{X}\ {\isacharparenleft}{\kern0pt}{\isasymlambda}{\isacharunderscore}{\kern0pt}\ {\isacharunderscore}{\kern0pt}{\isachardot}{\kern0pt}\ {\isacharbrackleft}{\kern0pt}{\isacharbrackright}{\kern0pt}{\isacharparenright}{\kern0pt}{\isacharparenright}{\kern0pt}\ {\isacharparenleft}{\kern0pt}{\isasymlambda}{\isacharunderscore}{\kern0pt}{\isachardot}{\kern0pt}\ \isaconst{True}{\isacharparenright}{\kern0pt}\ \isabound{s}\ \isabound{c}\ {\isasymlbrace}\isaconst{True}{\isasymrbrace}{\isacharparenright}{\kern0pt}{\isacharparenright}{\kern0pt}}%
}%
\SNIP{Hybrids-Paper-Statements:context:sri-ordv+1-0}{%
\isakeywordONE{context}\isamarkupfalse%
\ sri{\isacharunderscore}{\kern0pt}ordv%
}%
\SNIP{Hybrids-Paper-Statements:thm:sri-R-val+1-0}{%
\isakeywordONE{thm}\isamarkupfalse%
\ sri{\isacharunderscore}{\kern0pt}R{\isacharunderscore}{\kern0pt}val%
\isanewline%
}%
\SNIP{Hybrids-Paper-Statements:thm:sri-R-val+1-1}{%
\isa{\isaconst{sri{\isacharunderscore}{\kern0pt}ordv}\ \isavar{slt}\ \isavar{sR}\ {\isasymLongrightarrow}\ {\isasymexists}\isabound{s}{\isachardot}{\kern0pt}\ \isaconst{wosr}\ \isabound{s}\ {\isacharparenleft}{\kern0pt}\isavar{sR}\ \isavar{r}\ \isactrlbold {\isasymcdot}\ {\isacharparenleft}{\kern0pt}\isactrlbold n\isavar{a}{\isacharparenright}{\kern0pt}\ \isactrlbold {\isasymcdot}\ {\isacharparenleft}{\kern0pt}\isactrlbold n\isavar{b}{\isacharparenright}{\kern0pt}{\isacharparenright}{\kern0pt}\ {\isasymlbrace}\isavar{slt}\ \isavar{r}\ \isavar{a}\ \isavar{b}{\isasymrbrace}}%
}%
\SNIP{Hybrids-Paper-Statements:thm:sri-accs-zero+1-0}{%
\isakeywordONE{thm}\isamarkupfalse%
\ sri{\isacharunderscore}{\kern0pt}accs{\isacharunderscore}{\kern0pt}zero%
\isanewline%
}%
\SNIP{Hybrids-Paper-Statements:thm:sri-accs-zero+1-1}{%
\isa{\isaconst{sri{\isacharunderscore}{\kern0pt}ordv}\ \isavar{slt}\ \isavar{sR}\ {\isasymLongrightarrow}\ {\isadigit{0}}\ {\isasymin}\ \isaconst{sri{\isacharunderscore}{\kern0pt}ord{\isachardot}{\kern0pt}sri{\isacharunderscore}{\kern0pt}accs}\ \isavar{slt}\ \isavar{r}}%
}%
\SNIP{Hybrids-Paper-Statements:thm:sri-lex-trans+1-0}{%
\isakeywordONE{thm}\isamarkupfalse%
\ sri{\isacharunderscore}{\kern0pt}lex{\isacharunderscore}{\kern0pt}trans%
\isanewline%
}%
\SNIP{Hybrids-Paper-Statements:thm:sri-lex-trans+1-1}{%
\isa{\isaconst{sri{\isacharunderscore}{\kern0pt}ordv}\ \isavar{slt}\ \isavar{sR}\ {\isasymLongrightarrow}\ \isaconst{trans}\ {\isacharparenleft}{\kern0pt}\isaconst{sri{\isacharunderscore}{\kern0pt}ord{\isachardot}{\kern0pt}sri{\isacharunderscore}{\kern0pt}lex}\ \isavar{slt}{\isacharparenright}{\kern0pt}}%
}%
\SNIP{Hybrids-Paper-Statements:thm:sri-lt-irrefl+1-0}{%
\isakeywordONE{thm}\isamarkupfalse%
\ sri{\isacharunderscore}{\kern0pt}lt{\isacharunderscore}{\kern0pt}irrefl%
\isanewline%
}%
\SNIP{Hybrids-Paper-Statements:thm:sri-lt-irrefl+1-1}{%
\isa{\isaconst{sri{\isacharunderscore}{\kern0pt}ordv}\ \isavar{slt}\ \isavar{sR}\ {\isasymLongrightarrow}\ {\isasymnot}\ \isavar{slt}\ \isavar{r}\ \isavar{x}\ \isavar{x}}%
}%
\SNIP{Hybrids-Paper-Statements:thm:sri-lt-ntrans+1-0}{%
\isakeywordONE{thm}\isamarkupfalse%
\ sri{\isacharunderscore}{\kern0pt}lt{\isacharunderscore}{\kern0pt}ntrans%
\isanewline%
}%
\SNIP{Hybrids-Paper-Statements:thm:sri-lt-ntrans+1-1}{%
\isa{{\isasymlbrakk}\isaconst{sri{\isacharunderscore}{\kern0pt}ordv}\ \isavar{slt}\ \isavar{sR}{\isacharsemicolon}{\kern0pt}\ {\isasymnot}\ \isavar{slt}\ \isavar{r}\ \isavar{x}\ \isavar{y}{\isacharsemicolon}{\kern0pt}\ {\isasymnot}\ \isavar{slt}\ \isavar{r}\ \isavar{y}\ \isavar{z}{\isasymrbrakk}\ {\isasymLongrightarrow}\ {\isasymnot}\ \isavar{slt}\ \isavar{r}\ \isavar{x}\ \isavar{z}}%
}%
\SNIP{Hybrids-Paper-Statements:thm:sri-lt-trans+1-0}{%
\isakeywordONE{thm}\isamarkupfalse%
\ sri{\isacharunderscore}{\kern0pt}lt{\isacharunderscore}{\kern0pt}trans%
\isanewline%
}%
\SNIP{Hybrids-Paper-Statements:thm:sri-lt-trans+1-1}{%
\isa{{\isasymlbrakk}\isaconst{sri{\isacharunderscore}{\kern0pt}ordv}\ \isavar{slt}\ \isavar{sR}{\isacharsemicolon}{\kern0pt}\ \isavar{slt}\ \isavar{r}\ \isavar{x}\ \isavar{y}{\isacharsemicolon}{\kern0pt}\ \isavar{slt}\ \isavar{r}\ \isavar{y}\ \isavar{z}{\isasymrbrakk}\ {\isasymLongrightarrow}\ \isavar{slt}\ \isavar{r}\ \isavar{x}\ \isavar{z}}%
}%
\SNIP{Hybrids-Paper-Statements:thm:sri-lt-zero+1-0}{%
\isakeywordONE{thm}\isamarkupfalse%
\ sri{\isacharunderscore}{\kern0pt}lt{\isacharunderscore}{\kern0pt}zero%
\isanewline%
}%
\SNIP{Hybrids-Paper-Statements:thm:sri-lt-zero+1-1}{%
\isa{\isaconst{sri{\isacharunderscore}{\kern0pt}ordv}\ \isavar{slt}\ \isavar{sR}\ {\isasymLongrightarrow}\ {\isasymnot}\ \isavar{slt}\ \isavar{r}\ \isavar{x}\ {\isadigit{0}}}%
}%
\SNIP{Hybrids-Paper-Statements:context:sri-hostv+3-0}{%
\isakeywordONE{context}\isamarkupfalse%
\ sri{\isacharunderscore}{\kern0pt}hostv%
}%
\SNIP{Hybrids-Paper-Statements:thm:sri-gd-down+1-0}{%
\isakeywordONE{thm}\isamarkupfalse%
\ sri{\isacharunderscore}{\kern0pt}gd{\isacharunderscore}{\kern0pt}down%
\isanewline%
}%
\SNIP{Hybrids-Paper-Statements:thm:sri-gd-down+1-1}{%
\isa{{\isasymlbrakk}\isaconst{sri{\isacharunderscore}{\kern0pt}hostv}\ \isavar{slt}\ \isavar{sR}\ \isavar{E}\ \isavar{ar}\ \isavar{lv}\ \isavar{ante}\ \isavar{X}{\isacharsemicolon}{\kern0pt}\ {\isasymAnd}\isabound{j}{\isachardot}{\kern0pt}\ \isavar{lv}\ \isabound{j}\ {\isasymle}\ \isavar{rz}\ {\isasymLongrightarrow}\ \isavar{Kp}\ \isabound{j}{\isacharsemicolon}{\kern0pt}\ {\isasymAnd}\isabound{k}\ \isabound{ns}{\isachardot}{\kern0pt}\ {\isasymlbrakk}\isabound{k}\ {\isasymin}\ \isavar{E}{\isacharsemicolon}{\kern0pt}\ \isaconst{length}\ \isabound{ns}\ {\isacharequal}{\kern0pt}\ \isavar{ar}\ \isabound{k}{\isacharsemicolon}{\kern0pt}\ \isaconst{sri{\isacharunderscore}{\kern0pt}host{\isachardot}{\kern0pt}sri{\isacharunderscore}{\kern0pt}lowN}\ \isavar{slt}\ \isavar{ar}\ \isavar{lv}\ \isavar{rz}\ \isavar{{\isasymbeta}}\ \isabound{k}\ \isabound{ns}{\isacharsemicolon}{\kern0pt}\ \isavar{Llow}\ {\isacharparenleft}{\kern0pt}\isavar{lv}\ \isabound{k}{\isacharparenright}{\kern0pt}\ {\isacharparenleft}{\kern0pt}\isavar{ante}\ \isabound{k}\ {\isacharparenleft}{\kern0pt}\isaconst{map}\ \isaconst{trm{\isacharunderscore}{\kern0pt}num}\ \isabound{ns}{\isacharparenright}{\kern0pt}{\isacharparenright}{\kern0pt}{\isasymrbrakk}\ {\isasymLongrightarrow}\ \isavar{Ltop}\ {\isacharparenleft}{\kern0pt}\isavar{lv}\ \isabound{k}{\isacharparenright}{\kern0pt}\ {\isacharparenleft}{\kern0pt}\isavar{ante}\ \isabound{k}\ {\isacharparenleft}{\kern0pt}\isaconst{map}\ \isaconst{trm{\isacharunderscore}{\kern0pt}num}\ \isabound{ns}{\isacharparenright}{\kern0pt}{\isacharparenright}{\kern0pt}{\isacharsemicolon}{\kern0pt}\ \isaconst{sri{\isacharunderscore}{\kern0pt}host{\isachardot}{\kern0pt}rkh}\ \isavar{E}\ \isavar{ar}\ \isavar{lv}\ \isavar{ante}\ \isavar{X}\ \isavar{bnd}\ \isavar{Ltop}\ {\isacharparenleft}{\kern0pt}{\isasymlambda}{\isacharunderscore}{\kern0pt}{\isachardot}{\kern0pt}\ \isaconst{True}{\isacharparenright}{\kern0pt}\ \isavar{s}\ \isavar{t}\ \isavar{w}{\isasymrbrakk}\ {\isasymLongrightarrow}\ \isaconst{sri{\isacharunderscore}{\kern0pt}gd}\ \isavar{slt}\ \isavar{sR}\ \isavar{E}\ \isavar{lv}\ \isavar{ar}\ \isavar{rz}\ \isavar{{\isasymbeta}}\ {\isacharbraceleft}{\kern0pt}{\isacharbraceright}{\kern0pt}\ {\isacharbraceleft}{\kern0pt}{\isacharbraceright}{\kern0pt}\ \isavar{t}\ {\isasymlongrightarrow}\ {\isacharparenleft}{\kern0pt}{\isasymexists}\isabound{s{\isacharprime}{\kern0pt}}{\isachardot}{\kern0pt}\ \isaconst{sri{\isacharunderscore}{\kern0pt}host{\isachardot}{\kern0pt}rkh}\ \isavar{E}\ \isavar{ar}\ \isavar{lv}\ \isavar{ante}\ \isavar{X}\ \isavar{bnd}\ \isavar{Llow}\ \isavar{Kp}\ \isabound{s{\isacharprime}{\kern0pt}}\ \isavar{t}\ \isavar{w}{\isacharparenright}{\kern0pt}\ {\isasymand}\ \isaconst{sri{\isacharunderscore}{\kern0pt}host{\isachardot}{\kern0pt}sri{\isacharunderscore}{\kern0pt}gdh}\ \isavar{slt}\ \isavar{sR}\ \isavar{E}\ \isavar{ar}\ \isavar{lv}\ \isavar{rz}\ \isavar{{\isasymbeta}}\ \isavar{w}\isasep\isanewline%
}%
\SNIP{Hybrids-Paper-Statements:thm:sri-gd-down+1-2}{%
{\isasymlbrakk}\isaconst{sri{\isacharunderscore}{\kern0pt}hostv}\ \isavar{slt}\ \isavar{sR}\ \isavar{E}\ \isavar{ar}\ \isavar{lv}\ \isavar{ante}\ \isavar{X}{\isacharsemicolon}{\kern0pt}\ {\isasymAnd}\isabound{j}{\isachardot}{\kern0pt}\ \isavar{lv}\ \isabound{j}\ {\isasymle}\ \isavar{rz}\ {\isasymLongrightarrow}\ \isavar{Kp}\ \isabound{j}{\isacharsemicolon}{\kern0pt}\ {\isasymAnd}\isabound{k}\ \isabound{ns}{\isachardot}{\kern0pt}\ {\isasymlbrakk}\isabound{k}\ {\isasymin}\ \isavar{E}{\isacharsemicolon}{\kern0pt}\ \isaconst{length}\ \isabound{ns}\ {\isacharequal}{\kern0pt}\ \isavar{ar}\ \isabound{k}{\isacharsemicolon}{\kern0pt}\ \isaconst{sri{\isacharunderscore}{\kern0pt}host{\isachardot}{\kern0pt}sri{\isacharunderscore}{\kern0pt}lowN}\ \isavar{slt}\ \isavar{ar}\ \isavar{lv}\ \isavar{rz}\ \isavar{{\isasymbeta}}\ \isabound{k}\ \isabound{ns}{\isacharsemicolon}{\kern0pt}\ \isavar{Llow}\ {\isacharparenleft}{\kern0pt}\isavar{lv}\ \isabound{k}{\isacharparenright}{\kern0pt}\ {\isacharparenleft}{\kern0pt}\isavar{ante}\ \isabound{k}\ {\isacharparenleft}{\kern0pt}\isaconst{map}\ \isaconst{trm{\isacharunderscore}{\kern0pt}num}\ \isabound{ns}{\isacharparenright}{\kern0pt}{\isacharparenright}{\kern0pt}{\isasymrbrakk}\ {\isasymLongrightarrow}\ \isavar{Ltop}\ {\isacharparenleft}{\kern0pt}\isavar{lv}\ \isabound{k}{\isacharparenright}{\kern0pt}\ {\isacharparenleft}{\kern0pt}\isavar{ante}\ \isabound{k}\ {\isacharparenleft}{\kern0pt}\isaconst{map}\ \isaconst{trm{\isacharunderscore}{\kern0pt}num}\ \isabound{ns}{\isacharparenright}{\kern0pt}{\isacharparenright}{\kern0pt}{\isacharsemicolon}{\kern0pt}\ \isaconst{sri{\isacharunderscore}{\kern0pt}host{\isachardot}{\kern0pt}rko}\ \isavar{E}\ \isavar{ar}\ \isavar{lv}\ \isavar{ante}\ \isavar{X}\ \isavar{bnd}\ \isavar{Ltop}\ {\isacharparenleft}{\kern0pt}{\isasymlambda}{\isacharunderscore}{\kern0pt}{\isachardot}{\kern0pt}\ \isaconst{True}{\isacharparenright}{\kern0pt}\ \isavar{s}\ \isavar{t}\ \isavar{r}{\isasymrbrakk}\ {\isasymLongrightarrow}\ \isaconst{sri{\isacharunderscore}{\kern0pt}gd}\ \isavar{slt}\ \isavar{sR}\ \isavar{E}\ \isavar{lv}\ \isavar{ar}\ \isavar{rz}\ \isavar{{\isasymbeta}}\ {\isacharbraceleft}{\kern0pt}{\isacharbraceright}{\kern0pt}\ {\isacharbraceleft}{\kern0pt}{\isacharbraceright}{\kern0pt}\ \isavar{t}\ {\isasymlongrightarrow}\ {\isacharparenleft}{\kern0pt}{\isasymexists}\isabound{s{\isacharprime}{\kern0pt}}{\isachardot}{\kern0pt}\ \isaconst{sri{\isacharunderscore}{\kern0pt}host{\isachardot}{\kern0pt}rko}\ \isavar{E}\ \isavar{ar}\ \isavar{lv}\ \isavar{ante}\ \isavar{X}\ \isavar{bnd}\ \isavar{Llow}\ \isavar{Kp}\ \isabound{s{\isacharprime}{\kern0pt}}\ \isavar{t}\ \isavar{r}{\isacharparenright}{\kern0pt}}%
}%
\SNIP{Hybrids-Paper-Statements:thm:sri-level-down+1-0}{%
\isakeywordONE{thm}\isamarkupfalse%
\ sri{\isacharunderscore}{\kern0pt}level{\isacharunderscore}{\kern0pt}down%
\isanewline%
}%
\SNIP{Hybrids-Paper-Statements:thm:sri-level-down+1-1}{%
\isa{{\isasymlbrakk}\isaconst{sri{\isacharunderscore}{\kern0pt}hostv}\ \isavar{slt}\ \isavar{sR}\ \isavar{E}\ \isavar{ar}\ \isavar{lv}\ \isavar{ante}\ \isavar{X}{\isacharsemicolon}{\kern0pt}\ \isaconst{sri{\isacharunderscore}{\kern0pt}ok}\ \isavar{E}\ {\isacharparenleft}{\kern0pt}{\isasymlambda}\isabound{j}{\isachardot}{\kern0pt}\ \isavar{lv}\ \isabound{j}\ {\isacharless}{\kern0pt}\ \isavar{l}{\isacharparenright}{\kern0pt}\ \isavar{{\isasymphi}}{\isacharsemicolon}{\kern0pt}\ \isaconst{sri{\isacharunderscore}{\kern0pt}host{\isachardot}{\kern0pt}rko}\ \isavar{E}\ \isavar{ar}\ \isavar{lv}\ \isavar{ante}\ \isavar{X}\ \isavar{bnd}\ {\isacharparenleft}{\kern0pt}\isaconst{sri{\isacharunderscore}{\kern0pt}host{\isachardot}{\kern0pt}sri{\isacharunderscore}{\kern0pt}L}\ \isavar{slt}\ \isavar{E}\ \isavar{ar}\ \isavar{lv}\ \isavar{ante}\ \isavar{X}\ \isavar{bnd}{\isacharparenright}{\kern0pt}\ {\isacharparenleft}{\kern0pt}{\isasymlambda}{\isacharunderscore}{\kern0pt}{\isachardot}{\kern0pt}\ \isaconst{True}{\isacharparenright}{\kern0pt}\ \isavar{s}\ \isavar{{\isasymphi}}\ {\isasymlbrace}\isaconst{True}{\isasymrbrace}{\isasymrbrakk}\ {\isasymLongrightarrow}\ \isaconst{sri{\isacharunderscore}{\kern0pt}host{\isachardot}{\kern0pt}sri{\isacharunderscore}{\kern0pt}L}\ \isavar{slt}\ \isavar{E}\ \isavar{ar}\ \isavar{lv}\ \isavar{ante}\ \isavar{X}\ \isavar{bnd}\ \isavar{l}\ \isavar{{\isasymphi}}}%
}%
\SNIP{Hybrids-Paper-Statements:thm:sri-level-mono+1-0}{%
\isakeywordONE{thm}\isamarkupfalse%
\ sri{\isacharunderscore}{\kern0pt}level{\isacharunderscore}{\kern0pt}mono%
\isanewline%
}%
\SNIP{Hybrids-Paper-Statements:thm:sri-level-mono+1-1}{%
\isa{{\isasymlbrakk}\isaconst{sri{\isacharunderscore}{\kern0pt}hostv}\ \isavar{slt}\ \isavar{sR}\ \isavar{E}\ \isavar{ar}\ \isavar{lv}\ \isavar{ante}\ \isavar{X}{\isacharsemicolon}{\kern0pt}\ {\isacharparenleft}{\kern0pt}\isavar{lam{\isadigit{1}}{\isachardot}{\kern0pt}{\isadigit{0}}}{\isacharcomma}{\kern0pt}\ \isavar{lam{\isadigit{2}}{\isachardot}{\kern0pt}{\isadigit{0}}}{\isacharparenright}{\kern0pt}\ {\isasymin}\ \isaconst{sri{\isacharunderscore}{\kern0pt}ord{\isachardot}{\kern0pt}sri{\isacharunderscore}{\kern0pt}lex}\ \isavar{slt}\ {\isasymor}\ \isavar{lam{\isadigit{1}}{\isachardot}{\kern0pt}{\isadigit{0}}}\ {\isacharequal}{\kern0pt}\ \isavar{lam{\isadigit{2}}{\isachardot}{\kern0pt}{\isadigit{0}}}{\isacharsemicolon}{\kern0pt}\ \isaconst{sri{\isacharunderscore}{\kern0pt}host{\isachardot}{\kern0pt}sri{\isacharunderscore}{\kern0pt}T}\ \isavar{slt}\ \isavar{E}\ \isavar{ar}\ \isavar{lv}\ \isavar{ante}\ \isavar{X}\ \isavar{bnd}\ \isavar{lam{\isadigit{1}}{\isachardot}{\kern0pt}{\isadigit{0}}}\ \isavar{{\isasympsi}}{\isasymrbrakk}\ {\isasymLongrightarrow}\ \isaconst{sri{\isacharunderscore}{\kern0pt}host{\isachardot}{\kern0pt}sri{\isacharunderscore}{\kern0pt}T}\ \isavar{slt}\ \isavar{E}\ \isavar{ar}\ \isavar{lv}\ \isavar{ante}\ \isavar{X}\ \isavar{bnd}\ \isavar{lam{\isadigit{2}}{\isachardot}{\kern0pt}{\isadigit{0}}}\ \isavar{{\isasympsi}}}%
}%
\SNIP{Hybrids-Paper-Statements:thm:sri-lt-false-val+1-0}{%
\isakeywordONE{thm}\isamarkupfalse%
\ sri{\isacharunderscore}{\kern0pt}lt{\isacharunderscore}{\kern0pt}false{\isacharunderscore}{\kern0pt}val%
\isanewline%
}%
\SNIP{Hybrids-Paper-Statements:thm:sri-lt-false-val+1-1}{%
\isa{{\isasymlbrakk}\isaconst{sri{\isacharunderscore}{\kern0pt}hostv}\ \isavar{slt}\ \isavar{sR}\ \isavar{E}\ \isavar{ar}\ \isavar{lv}\ \isavar{ante}\ \isavar{X}{\isacharsemicolon}{\kern0pt}\ {\isasymnot}\ \isavar{slt}\ \isavar{r}\ \isavar{k}\ \isavar{{\isasymbeta}}{\isasymrbrakk}\ {\isasymLongrightarrow}\ {\isasymexists}\isabound{s}{\isachardot}{\kern0pt}\ \isaconst{sri{\isacharunderscore}{\kern0pt}host{\isachardot}{\kern0pt}rko}\ \isavar{E}\ \isavar{ar}\ \isavar{lv}\ \isavar{ante}\ \isavar{X}\ \isavar{bnd}\ \isavar{L}\ \isavar{Kp}\ \isabound{s}\ {\isacharparenleft}{\kern0pt}\isactrlbold {\isasymnot}\isavar{sR}\ \isavar{r}\ \isactrlbold {\isasymcdot}\ {\isacharparenleft}{\kern0pt}\isactrlbold n\isavar{k}{\isacharparenright}{\kern0pt}\ \isactrlbold {\isasymcdot}\ {\isacharparenleft}{\kern0pt}\isactrlbold n\isavar{{\isasymbeta}}{\isacharparenright}{\kern0pt}{\isacharparenright}{\kern0pt}\ {\isasymlbrace}\isaconst{True}{\isasymrbrace}}%
}%
\SNIP{Hybrids-Paper-Statements:thm:sri-lt-not-false+1-0}{%
\isakeywordONE{thm}\isamarkupfalse%
\ sri{\isacharunderscore}{\kern0pt}lt{\isacharunderscore}{\kern0pt}not{\isacharunderscore}{\kern0pt}false%
\isanewline%
}%
\SNIP{Hybrids-Paper-Statements:thm:sri-lt-not-false+1-1}{%
\isa{{\isasymlbrakk}\isaconst{sri{\isacharunderscore}{\kern0pt}hostv}\ \isavar{slt}\ \isavar{sR}\ \isavar{E}\ \isavar{ar}\ \isavar{lv}\ \isavar{ante}\ \isavar{X}{\isacharsemicolon}{\kern0pt}\ {\isasymnot}\ \isavar{slt}\ \isavar{r}\ \isavar{k}\ \isavar{{\isasymbeta}}{\isasymrbrakk}\ {\isasymLongrightarrow}\ {\isasymnot}\ \isaconst{sri{\isacharunderscore}{\kern0pt}host{\isachardot}{\kern0pt}rko}\ \isavar{E}\ \isavar{ar}\ \isavar{lv}\ \isavar{ante}\ \isavar{X}\ \isavar{bnd}\ \isavar{L}\ \isavar{Kp}\ \isavar{s}\ {\isacharparenleft}{\kern0pt}\isactrlbold {\isasymnot}\isavar{sR}\ \isavar{r}\ \isactrlbold {\isasymcdot}\ {\isacharparenleft}{\kern0pt}\isactrlbold n\isavar{k}{\isacharparenright}{\kern0pt}\ \isactrlbold {\isasymcdot}\ {\isacharparenleft}{\kern0pt}\isactrlbold n\isavar{{\isasymbeta}}{\isacharparenright}{\kern0pt}{\isacharparenright}{\kern0pt}\ {\isasymlbrace}\isaconst{False}{\isasymrbrace}}%
}%
\SNIP{Hybrids-Paper-Statements:context:sri-host-lv+3-0}{%
\isakeywordONE{context}\isamarkupfalse%
\ sri{\isacharunderscore}{\kern0pt}host{\isacharunderscore}{\kern0pt}lv%
}%
\SNIP{Hybrids-Paper-Statements:thm:sri-lvl-downO+1-0}{%
\isakeywordONE{thm}\isamarkupfalse%
\ sri{\isacharunderscore}{\kern0pt}lvl{\isacharunderscore}{\kern0pt}downO%
\isanewline%
}%
\SNIP{Hybrids-Paper-Statements:thm:sri-lvl-downO+1-1}{%
\isa{{\isasymlbrakk}\isaconst{sri{\isacharunderscore}{\kern0pt}host{\isacharunderscore}{\kern0pt}lv}\ \isavar{slt}\ \isavar{sR}\ \isavar{E}\ \isavar{ar}\ \isavar{lv}\ \isavar{ante}\ \isavar{X}{\isacharsemicolon}{\kern0pt}\ \isavar{k}\ {\isasymin}\ \isavar{E}{\isacharsemicolon}{\kern0pt}\ \isaconst{length}\ \isavar{ns}\ {\isacharequal}{\kern0pt}\ \isavar{ar}\ \isavar{k}{\isacharsemicolon}{\kern0pt}\ \isaconst{sri{\isacharunderscore}{\kern0pt}host{\isachardot}{\kern0pt}rko}\ \isavar{E}\ \isavar{ar}\ \isavar{lv}\ \isavar{ante}\ \isavar{X}\ \isavar{bnd}\ {\isacharparenleft}{\kern0pt}\isaconst{sri{\isacharunderscore}{\kern0pt}host{\isachardot}{\kern0pt}sri{\isacharunderscore}{\kern0pt}LO}\ \isavar{E}\ \isavar{ar}\ \isavar{lv}\ \isavar{ante}\ \isavar{X}\ \isavar{bnd}{\isacharparenright}{\kern0pt}\ {\isacharparenleft}{\kern0pt}{\isasymlambda}{\isacharunderscore}{\kern0pt}{\isachardot}{\kern0pt}\ \isaconst{True}{\isacharparenright}{\kern0pt}\ \isavar{s}\ {\isacharparenleft}{\kern0pt}\isavar{ante}\ \isavar{k}\ {\isacharparenleft}{\kern0pt}\isaconst{map}\ \isaconst{trm{\isacharunderscore}{\kern0pt}num}\ \isavar{ns}{\isacharparenright}{\kern0pt}{\isacharparenright}{\kern0pt}\ {\isasymlbrace}\isaconst{True}{\isasymrbrace}{\isasymrbrakk}\ {\isasymLongrightarrow}\ \isaconst{sri{\isacharunderscore}{\kern0pt}host{\isachardot}{\kern0pt}sri{\isacharunderscore}{\kern0pt}LO}\ \isavar{E}\ \isavar{ar}\ \isavar{lv}\ \isavar{ante}\ \isavar{X}\ \isavar{bnd}\ {\isacharparenleft}{\kern0pt}\isavar{lv}\ \isavar{k}{\isacharparenright}{\kern0pt}\ {\isacharparenleft}{\kern0pt}\isavar{ante}\ \isavar{k}\ {\isacharparenleft}{\kern0pt}\isaconst{map}\ \isaconst{trm{\isacharunderscore}{\kern0pt}num}\ \isavar{ns}{\isacharparenright}{\kern0pt}{\isacharparenright}{\kern0pt}}%
}%
\SNIP{Hybrids-Paper-Statements:context:rim-host-top+2-0}{%
\isakeywordONE{context}\isamarkupfalse%
\ rim{\isacharunderscore}{\kern0pt}host{\isacharunderscore}{\kern0pt}top%
}%
\SNIP{Hybrids-Paper-Statements:thm:top-E+1-0}{%
\isakeywordONE{thm}\isamarkupfalse%
\ top{\isacharunderscore}{\kern0pt}E%
\isanewline%
}%
\SNIP{Hybrids-Paper-Statements:thm:top-E+1-1}{%
\isa{{\isasymlbrakk}\isaconst{rim{\isacharunderscore}{\kern0pt}host{\isacharunderscore}{\kern0pt}top}\ \isavar{W}\ \isavar{HS}\ \isavar{ent}\ \isavar{imp}{\isacharsemicolon}{\kern0pt}\ \isavar{ent}\ \isavar{{\isasymGamma}}\ {\isacharparenleft}{\kern0pt}\isavar{imp}\ \isavar{D}\ \isavar{x}\ \isavar{x{\isacharprime}{\kern0pt}}\ \isavar{w}\ \isavar{es}\ \isavar{b}{\isacharparenright}{\kern0pt}{\isacharsemicolon}{\kern0pt}\ \isavar{ent}\ \isavar{{\isasymGamma}}\ {\isacharparenleft}{\kern0pt}\isaconst{rim{\isacharunderscore}{\kern0pt}hyp}\ \isavar{imp}\ \isavar{D}\ \isaconst{gmsV}\ \isavar{es}\ \isavar{x}\ \isavar{x{\isacharprime}{\kern0pt}}\ \isavar{w}{\isacharparenright}{\kern0pt}{\isacharsemicolon}{\kern0pt}\ \isavar{W}\ \isavar{b}{\isasymrbrakk}\ {\isasymLongrightarrow}\ \isavar{ent}\ \isavar{{\isasymGamma}}\ \isavar{b}}%
}%
\SNIP{Hybrids-Paper-Statements:thm:top-I+1-0}{%
\isakeywordONE{thm}\isamarkupfalse%
\ top{\isacharunderscore}{\kern0pt}I%
\isanewline%
}%
\SNIP{Hybrids-Paper-Statements:thm:top-I+1-1}{%
\isa{{\isasymlbrakk}\isaconst{rim{\isacharunderscore}{\kern0pt}host{\isacharunderscore}{\kern0pt}top}\ \isavar{W}\ \isavar{HS}\ \isavar{ent}\ \isavar{imp}{\isacharsemicolon}{\kern0pt}\ \isavar{ent}\ \isavar{{\isasymGamma}}\ {\isacharparenleft}{\kern0pt}\isavar{x}\ \isactrlbold N{\isacharparenright}{\kern0pt}{\isacharsemicolon}{\kern0pt}\ \isavar{ent}\ \isavar{{\isasymGamma}}\ {\isacharparenleft}{\kern0pt}\isavar{x{\isacharprime}{\kern0pt}}\ \isactrlbold N{\isacharparenright}{\kern0pt}{\isacharsemicolon}{\kern0pt}\ \isavar{ent}\ \isavar{{\isasymGamma}}\ {\isacharparenleft}{\kern0pt}\isavar{w}\ \isactrlbold N{\isacharparenright}{\kern0pt}{\isacharsemicolon}{\kern0pt}\ {\isasymforall}\isabound{e}{\isasymin}\isaconst{set}\ \isavar{es}{\isachardot}{\kern0pt}\ \isavar{ent}\ \isavar{{\isasymGamma}}\ {\isacharparenleft}{\kern0pt}\isabound{e}\ \isactrlbold N{\isacharparenright}{\kern0pt}{\isacharsemicolon}{\kern0pt}\ \isavar{ent}\ {\isacharparenleft}{\kern0pt}\isaconst{rim{\isacharunderscore}{\kern0pt}hyp}\ \isavar{imp}\ \isavar{D}\ \isaconst{gmsV}\ \isavar{es}\ \isavar{x}\ \isavar{x{\isacharprime}{\kern0pt}}\ \isavar{w}\ {\isasymtriangleright}\ \isavar{{\isasymGamma}}{\isacharparenright}{\kern0pt}\ \isavar{b}{\isasymrbrakk}\ {\isasymLongrightarrow}\ \isavar{ent}\ \isavar{{\isasymGamma}}\ {\isacharparenleft}{\kern0pt}\isavar{imp}\ \isavar{D}\ \isavar{x}\ \isavar{x{\isacharprime}{\kern0pt}}\ \isavar{w}\ \isavar{es}\ \isavar{b}{\isacharparenright}{\kern0pt}}%
}%
\SNIP{Hybrids-Paper-Statements:thm:top-S+1-0}{%
\isakeywordONE{thm}\isamarkupfalse%
\ top{\isacharunderscore}{\kern0pt}S%
\isanewline%
}%
\SNIP{Hybrids-Paper-Statements:thm:top-S+1-1}{%
\isa{\isaconst{rim{\isacharunderscore}{\kern0pt}host{\isacharunderscore}{\kern0pt}top}\ \isavar{W}\ \isavar{HS}\ \isavar{ent}\ \isavar{imp}\ {\isasymLongrightarrow}\ \isaconst{rim{\isacharunderscore}{\kern0pt}impS}\ \isavar{imp}}%
}%
\SNIP{Hybrids-Paper-Statements:thm:top-WW+1-0}{%
\isakeywordONE{thm}\isamarkupfalse%
\ top{\isacharunderscore}{\kern0pt}WW%
\isanewline%
}%
\SNIP{Hybrids-Paper-Statements:thm:top-WW+1-1}{%
\isa{{\isasymlbrakk}\isaconst{rim{\isacharunderscore}{\kern0pt}host{\isacharunderscore}{\kern0pt}top}\ \isavar{W}\ \isavar{HS}\ \isavar{ent}\ \isavar{imp}{\isacharsemicolon}{\kern0pt}\ \isavar{W}\ \isavar{x}{\isacharsemicolon}{\kern0pt}\ \isavar{W}\ \isavar{x{\isacharprime}{\kern0pt}}{\isacharsemicolon}{\kern0pt}\ \isavar{W}\ \isavar{w}{\isacharsemicolon}{\kern0pt}\ {\isasymforall}\isabound{e}{\isasymin}\isaconst{set}\ \isavar{es}{\isachardot}{\kern0pt}\ \isavar{W}\ \isabound{e}{\isacharsemicolon}{\kern0pt}\ \isavar{W}\ \isavar{b}{\isasymrbrakk}\ {\isasymLongrightarrow}\ \isavar{W}\ {\isacharparenleft}{\kern0pt}\isavar{imp}\ \isavar{D}\ \isavar{x}\ \isavar{x{\isacharprime}{\kern0pt}}\ \isavar{w}\ \isavar{es}\ \isavar{b}{\isacharparenright}{\kern0pt}}%
}%
\SNIP{Hybrids-Paper-Statements:context:sri-cod+1-0}{%
\isakeywordONE{context}\isamarkupfalse%
\ sri{\isacharunderscore}{\kern0pt}cod%
}%
\SNIP{Hybrids-Paper-Statements:thm:E-code+3-0}{%
\isakeywordONE{thm}\isamarkupfalse%
\ E{\isacharunderscore}{\kern0pt}code%
\isanewline%
}%
\SNIP{Hybrids-Paper-Statements:thm:E-code+3-1}{%
\isa{{\isasymlbrakk}\isaconst{sri{\isacharunderscore}{\kern0pt}cod}\ \isavar{E}{\isacharsemicolon}{\kern0pt}\ \isavar{k}\ {\isasymin}\ \isavar{E}{\isasymrbrakk}\ {\isasymLongrightarrow}\ {\isadigit{1}}{\isadigit{0}}\ {\isasymle}\ \isavar{k}}%
}%
\SNIP{Hybrids-Paper-Statements:thm:sri-gd-app0+3-0}{%
\isakeywordONE{thm}\isamarkupfalse%
\ sri{\isacharunderscore}{\kern0pt}gd{\isacharunderscore}{\kern0pt}app{\isadigit{0}}%
\isanewline%
}%
\SNIP{Hybrids-Paper-Statements:thm:sri-gd-app0+3-1}{%
\isa{{\isasymlbrakk}\isaconst{sri{\isacharunderscore}{\kern0pt}cod}\ \isavar{E}{\isacharsemicolon}{\kern0pt}\ \isaconst{sri{\isacharunderscore}{\kern0pt}gd}\ \isavar{slt}\ \isavar{sR}\ \isavar{E}\ \isavar{rk}\ \isavar{ar}\ \isavar{r{\isadigit{0}}{\isachardot}{\kern0pt}{\isadigit{0}}}\ \isavar{{\isasymbeta}}\ {\isacharbraceleft}{\kern0pt}{\isacharbraceright}{\kern0pt}\ {\isacharbraceleft}{\kern0pt}{\isacharbraceright}{\kern0pt}\ {\isacharparenleft}{\kern0pt}\isavar{t}\ \isactrlbold {\isasymcdot}\ \isavar{u}{\isacharparenright}{\kern0pt}{\isacharsemicolon}{\kern0pt}\ {\isasymlbrakk}\isaconst{sri{\isacharunderscore}{\kern0pt}gd}\ \isavar{slt}\ \isavar{sR}\ \isavar{E}\ \isavar{rk}\ \isavar{ar}\ \isavar{r{\isadigit{0}}{\isachardot}{\kern0pt}{\isadigit{0}}}\ \isavar{{\isasymbeta}}\ {\isacharbraceleft}{\kern0pt}{\isacharbraceright}{\kern0pt}\ {\isacharbraceleft}{\kern0pt}{\isacharbraceright}{\kern0pt}\ \isavar{t}{\isacharsemicolon}{\kern0pt}\ \isaconst{sri{\isacharunderscore}{\kern0pt}gd}\ \isavar{slt}\ \isavar{sR}\ \isavar{E}\ \isavar{rk}\ \isavar{ar}\ \isavar{r{\isadigit{0}}{\isachardot}{\kern0pt}{\isadigit{0}}}\ \isavar{{\isasymbeta}}\ {\isacharbraceleft}{\kern0pt}{\isacharbraceright}{\kern0pt}\ {\isacharbraceleft}{\kern0pt}{\isacharbraceright}{\kern0pt}\ \isavar{u}{\isasymrbrakk}\ {\isasymLongrightarrow}\ \isavar{thesis}{\isacharsemicolon}{\kern0pt}\ {\isasymAnd}\isabound{b}{\isachardot}{\kern0pt}\ {\isasymlbrakk}\isavar{t}\ {\isacharequal}{\kern0pt}\ \isactrlbold A{\isacharsemicolon}{\kern0pt}\ \isavar{u}\ {\isacharequal}{\kern0pt}\ \isactrlbold {\isasymlambda}\isabound{b}{\isacharsemicolon}{\kern0pt}\ \isaconst{sri{\isacharunderscore}{\kern0pt}gd}\ \isavar{slt}\ \isavar{sR}\ \isavar{E}\ \isavar{rk}\ \isavar{ar}\ \isavar{r{\isadigit{0}}{\isachardot}{\kern0pt}{\isadigit{0}}}\ \isavar{{\isasymbeta}}\ {\isacharbraceleft}{\kern0pt}{\isadigit{0}}{\isacharbraceright}{\kern0pt}\ {\isacharbraceleft}{\kern0pt}{\isacharbraceright}{\kern0pt}\ \isabound{b}{\isasymrbrakk}\ {\isasymLongrightarrow}\ \isavar{thesis}{\isacharsemicolon}{\kern0pt}\ {\isasymAnd}\isabound{b}\ \isabound{k}{\isachardot}{\kern0pt}\ {\isasymlbrakk}\isavar{t}\ {\isacharequal}{\kern0pt}\ \isactrlbold {\isasymlambda}\isabound{b}{\isacharsemicolon}{\kern0pt}\ \isavar{u}\ {\isacharequal}{\kern0pt}\ \isactrlbold n\isabound{k}{\isacharsemicolon}{\kern0pt}\ \isaconst{sri{\isacharunderscore}{\kern0pt}gd}\ \isavar{slt}\ \isavar{sR}\ \isavar{E}\ \isavar{rk}\ \isavar{ar}\ \isavar{r{\isadigit{0}}{\isachardot}{\kern0pt}{\isadigit{0}}}\ \isavar{{\isasymbeta}}\ {\isacharbraceleft}{\kern0pt}{\isadigit{0}}{\isacharbraceright}{\kern0pt}\ {\isacharbraceleft}{\kern0pt}{\isacharbraceright}{\kern0pt}\ \isabound{b}{\isasymrbrakk}\ {\isasymLongrightarrow}\ \isavar{thesis}{\isacharsemicolon}{\kern0pt}\ {\isasymAnd}\isabound{j}\ \isabound{k}{\isachardot}{\kern0pt}\ {\isasymlbrakk}\isavar{t}\ {\isacharequal}{\kern0pt}\ \isaconst{trmOpr}\ \isabound{j}\ {\isadigit{0}}\ {\isacharbrackleft}{\kern0pt}{\isacharbrackright}{\kern0pt}{\isacharsemicolon}{\kern0pt}\ \isabound{j}\ {\isasymin}\ \isavar{E}{\isacharsemicolon}{\kern0pt}\ \isavar{rk}\ \isabound{j}\ {\isacharequal}{\kern0pt}\ \isavar{r{\isadigit{0}}{\isachardot}{\kern0pt}{\isadigit{0}}}{\isacharsemicolon}{\kern0pt}\ {\isadigit{0}}\ {\isacharless}{\kern0pt}\ \isavar{ar}\ \isabound{j}{\isacharsemicolon}{\kern0pt}\ \isavar{u}\ {\isacharequal}{\kern0pt}\ \isactrlbold n\isabound{k}{\isacharsemicolon}{\kern0pt}\ \isavar{slt}\ \isavar{r{\isadigit{0}}{\isachardot}{\kern0pt}{\isadigit{0}}}\ \isabound{k}\ \isavar{{\isasymbeta}}{\isasymrbrakk}\ {\isasymLongrightarrow}\ \isavar{thesis}{\isasymrbrakk}\ {\isasymLongrightarrow}\ \isavar{thesis}}%
}%
\SNIP{Hybrids-Paper-Statements:thm:sri-gd-bsub+3-0}{%
\isakeywordONE{thm}\isamarkupfalse%
\ sri{\isacharunderscore}{\kern0pt}gd{\isacharunderscore}{\kern0pt}bsub%
\isanewline%
}%
\SNIP{Hybrids-Paper-Statements:thm:sri-gd-bsub+3-1}{%
\isa{{\isasymlbrakk}\isaconst{sri{\isacharunderscore}{\kern0pt}cod}\ \isavar{E}{\isacharsemicolon}{\kern0pt}\ \isaconst{sri{\isacharunderscore}{\kern0pt}gd}\ \isavar{slt}\ \isavar{sR}\ \isavar{E}\ \isavar{rk}\ \isavar{ar}\ \isavar{r{\isadigit{0}}{\isachardot}{\kern0pt}{\isadigit{0}}}\ \isavar{{\isasymbeta}}\ {\isacharbraceleft}{\kern0pt}{\isacharbraceright}{\kern0pt}\ {\isacharbraceleft}{\kern0pt}{\isacharbraceright}{\kern0pt}\ \isavar{b}{\isacharsemicolon}{\kern0pt}\ \isaconst{sri{\isacharunderscore}{\kern0pt}gd}\ \isavar{slt}\ \isavar{sR}\ \isavar{E}\ \isavar{rk}\ \isavar{ar}\ \isavar{r{\isadigit{0}}{\isachardot}{\kern0pt}{\isadigit{0}}}\ \isavar{{\isasymbeta}}\ {\isacharbraceleft}{\kern0pt}{\isacharbraceright}{\kern0pt}\ {\isacharbraceleft}{\kern0pt}{\isacharbraceright}{\kern0pt}\ \isavar{u}{\isacharsemicolon}{\kern0pt}\ \isaconst{Syntax{\isacharunderscore}{\kern0pt}Term{\isachardot}{\kern0pt}closed}\ {\isacharparenleft}{\kern0pt}\isavar{sR}\ \isavar{r{\isadigit{0}}{\isachardot}{\kern0pt}{\isadigit{0}}}{\isacharparenright}{\kern0pt}{\isasymrbrakk}\ {\isasymLongrightarrow}\ \isaconst{sri{\isacharunderscore}{\kern0pt}gd}\ \isavar{slt}\ \isavar{sR}\ \isavar{E}\ \isavar{rk}\ \isavar{ar}\ \isavar{r{\isadigit{0}}{\isachardot}{\kern0pt}{\isadigit{0}}}\ \isavar{{\isasymbeta}}\ {\isacharbraceleft}{\kern0pt}{\isacharbraceright}{\kern0pt}\ {\isacharbraceleft}{\kern0pt}{\isacharbraceright}{\kern0pt}\ {\isacharparenleft}{\kern0pt}\isaconst{bsub}\ \isavar{u}\ \isavar{b}{\isacharparenright}{\kern0pt}}%
}%
\SNIP{Hybrids-Paper-Statements:thm:sri-gd-c-inv+3-0}{%
\isakeywordONE{thm}\isamarkupfalse%
\ sri{\isacharunderscore}{\kern0pt}gd{\isacharunderscore}{\kern0pt}c{\isacharunderscore}{\kern0pt}inv%
\isanewline%
}%
\SNIP{Hybrids-Paper-Statements:thm:sri-gd-c-inv+3-1}{%
\isa{{\isasymlbrakk}\isaconst{sri{\isacharunderscore}{\kern0pt}cod}\ \isavar{E}{\isacharsemicolon}{\kern0pt}\ \isaconst{sri{\isacharunderscore}{\kern0pt}gd}\ \isavar{slt}\ \isavar{sR}\ \isavar{E}\ \isavar{rk}\ \isavar{ar}\ \isavar{r{\isadigit{0}}{\isachardot}{\kern0pt}{\isadigit{0}}}\ \isavar{{\isasymbeta}}\ \isavar{N}\ \isavar{M}\ {\isacharparenleft}{\kern0pt}\isaconst{trmOpr}\ \isavar{k}\ {\isadigit{0}}\ {\isacharbrackleft}{\kern0pt}{\isacharbrackright}{\kern0pt}{\isacharparenright}{\kern0pt}{\isacharsemicolon}{\kern0pt}\ \isavar{k}\ {\isasymin}\ \isavar{E}{\isasymrbrakk}\ {\isasymLongrightarrow}\ \isavar{rk}\ \isavar{k}\ {\isacharless}{\kern0pt}\ \isavar{r{\isadigit{0}}{\isachardot}{\kern0pt}{\isadigit{0}}}}%
}%
\SNIP{Hybrids-Paper-Statements:thm:sri-gd-inst+3-0}{%
\isakeywordONE{thm}\isamarkupfalse%
\ sri{\isacharunderscore}{\kern0pt}gd{\isacharunderscore}{\kern0pt}inst%
\isanewline%
}%
\SNIP{Hybrids-Paper-Statements:thm:sri-gd-inst+3-1}{%
\isa{{\isasymlbrakk}\isaconst{sri{\isacharunderscore}{\kern0pt}cod}\ \isavar{E}{\isacharsemicolon}{\kern0pt}\ \isaconst{sri{\isacharunderscore}{\kern0pt}gd}\ \isavar{slt}\ \isavar{sR}\ \isavar{E}\ \isavar{rk}\ \isavar{ar}\ \isavar{r{\isadigit{0}}{\isachardot}{\kern0pt}{\isadigit{0}}}\ \isavar{{\isasymbeta}}\ {\isacharbraceleft}{\kern0pt}{\isadigit{0}}{\isacharbraceright}{\kern0pt}\ {\isacharbraceleft}{\kern0pt}{\isacharbraceright}{\kern0pt}\ \isavar{b}{\isacharsemicolon}{\kern0pt}\ \isaconst{Syntax{\isacharunderscore}{\kern0pt}Term{\isachardot}{\kern0pt}closed}\ {\isacharparenleft}{\kern0pt}\isavar{sR}\ \isavar{r{\isadigit{0}}{\isachardot}{\kern0pt}{\isadigit{0}}}{\isacharparenright}{\kern0pt}{\isasymrbrakk}\ {\isasymLongrightarrow}\ \isaconst{sri{\isacharunderscore}{\kern0pt}gd}\ \isavar{slt}\ \isavar{sR}\ \isavar{E}\ \isavar{rk}\ \isavar{ar}\ \isavar{r{\isadigit{0}}{\isachardot}{\kern0pt}{\isadigit{0}}}\ \isavar{{\isasymbeta}}\ {\isacharbraceleft}{\kern0pt}{\isacharbraceright}{\kern0pt}\ {\isacharbraceleft}{\kern0pt}{\isacharbraceright}{\kern0pt}\ {\isacharparenleft}{\kern0pt}\isaconst{bsub}\ {\isacharparenleft}{\kern0pt}\isactrlbold n\isavar{k}{\isacharparenright}{\kern0pt}\ \isavar{b}{\isacharparenright}{\kern0pt}}%
}%
\SNIP{Hybrids-Paper-Statements:thm:sri-gd-num+3-0}{%
\isakeywordONE{thm}\isamarkupfalse%
\ sri{\isacharunderscore}{\kern0pt}gd{\isacharunderscore}{\kern0pt}num%
\isanewline%
}%
\SNIP{Hybrids-Paper-Statements:thm:sri-gd-num+3-1}{%
\isa{\isaconst{sri{\isacharunderscore}{\kern0pt}cod}\ \isavar{E}\ {\isasymLongrightarrow}\ \isaconst{sri{\isacharunderscore}{\kern0pt}gd}\ \isavar{slt}\ \isavar{sR}\ \isavar{E}\ \isavar{rk}\ \isavar{ar}\ \isavar{r{\isadigit{0}}{\isachardot}{\kern0pt}{\isadigit{0}}}\ \isavar{{\isasymbeta}}\ \isavar{N}\ \isavar{M}\ {\isacharparenleft}{\kern0pt}\isactrlbold n\isavar{k}{\isacharparenright}{\kern0pt}}%
}%
\SNIP{Hybrids-Paper-Statements:thm:sri-gd-or0+3-0}{%
\isakeywordONE{thm}\isamarkupfalse%
\ sri{\isacharunderscore}{\kern0pt}gd{\isacharunderscore}{\kern0pt}or{\isadigit{0}}%
\isanewline%
}%
\SNIP{Hybrids-Paper-Statements:thm:sri-gd-or0+3-1}{%
\isa{{\isasymlbrakk}\isaconst{sri{\isacharunderscore}{\kern0pt}cod}\ \isavar{E}{\isacharsemicolon}{\kern0pt}\ \isaconst{sri{\isacharunderscore}{\kern0pt}gd}\ \isavar{slt}\ \isavar{sR}\ \isavar{E}\ \isavar{rk}\ \isavar{ar}\ \isavar{r{\isadigit{0}}{\isachardot}{\kern0pt}{\isadigit{0}}}\ \isavar{{\isasymbeta}}\ {\isacharbraceleft}{\kern0pt}{\isacharbraceright}{\kern0pt}\ {\isacharbraceleft}{\kern0pt}{\isacharbraceright}{\kern0pt}\ {\isacharparenleft}{\kern0pt}\isavar{a}\ \isactrlbold {\isasymor}\ \isavar{b}{\isacharparenright}{\kern0pt}{\isacharsemicolon}{\kern0pt}\ \isaconst{wft}\ {\isacharparenleft}{\kern0pt}\isavar{sR}\ \isavar{r{\isadigit{0}}{\isachardot}{\kern0pt}{\isadigit{0}}}{\isacharparenright}{\kern0pt}{\isasymrbrakk}\ {\isasymLongrightarrow}\ \isaconst{sri{\isacharunderscore}{\kern0pt}gd}\ \isavar{slt}\ \isavar{sR}\ \isavar{E}\ \isavar{rk}\ \isavar{ar}\ \isavar{r{\isadigit{0}}{\isachardot}{\kern0pt}{\isadigit{0}}}\ \isavar{{\isasymbeta}}\ {\isacharbraceleft}{\kern0pt}{\isacharbraceright}{\kern0pt}\ {\isacharbraceleft}{\kern0pt}{\isacharbraceright}{\kern0pt}\ \isavar{a}\ {\isasymand}\ {\isacharparenleft}{\kern0pt}\isaconst{sri{\isacharunderscore}{\kern0pt}gd}\ \isavar{slt}\ \isavar{sR}\ \isavar{E}\ \isavar{rk}\ \isavar{ar}\ \isavar{r{\isadigit{0}}{\isachardot}{\kern0pt}{\isadigit{0}}}\ \isavar{{\isasymbeta}}\ {\isacharbraceleft}{\kern0pt}{\isacharbraceright}{\kern0pt}\ {\isacharbraceleft}{\kern0pt}{\isacharbraceright}{\kern0pt}\ \isavar{b}\ {\isasymor}\ {\isacharparenleft}{\kern0pt}{\isasymexists}\isabound{k}{\isachardot}{\kern0pt}\ \isavar{a}\ {\isacharequal}{\kern0pt}\ \isactrlbold {\isasymnot}\isavar{sR}\ \isavar{r{\isadigit{0}}{\isachardot}{\kern0pt}{\isadigit{0}}}\ \isactrlbold {\isasymcdot}\ {\isacharparenleft}{\kern0pt}\isactrlbold n\isabound{k}{\isacharparenright}{\kern0pt}\ \isactrlbold {\isasymcdot}\ {\isacharparenleft}{\kern0pt}\isactrlbold n\isavar{{\isasymbeta}}{\isacharparenright}{\kern0pt}\ {\isasymand}\ {\isasymnot}\ \isavar{slt}\ \isavar{r{\isadigit{0}}{\isachardot}{\kern0pt}{\isadigit{0}}}\ \isabound{k}\ \isavar{{\isasymbeta}}{\isacharparenright}{\kern0pt}\ {\isasymor}\ {\isacharparenleft}{\kern0pt}{\isasymexists}\isabound{m}\ \isabound{k}{\isachardot}{\kern0pt}\ \isavar{a}\ {\isacharequal}{\kern0pt}\ \isactrlbold {\isasymnot}\isactrlbold n\isabound{m}\ \isactrlbold {\isacharequal}{\kern0pt}\ \isactrlbold n\isabound{k}\ {\isasymand}\ \isabound{m}\ {\isasymnoteq}\ \isabound{k}{\isacharparenright}{\kern0pt}{\isacharparenright}{\kern0pt}}%
}%
\SNIP{Hybrids-Paper-Statements:thm:sri-gd-subst+3-0}{%
\isakeywordONE{thm}\isamarkupfalse%
\ sri{\isacharunderscore}{\kern0pt}gd{\isacharunderscore}{\kern0pt}subst%
\isanewline%
}%
\SNIP{Hybrids-Paper-Statements:thm:sri-gd-subst+3-1}{%
\isa{{\isasymlbrakk}\isaconst{sri{\isacharunderscore}{\kern0pt}cod}\ \isavar{E}{\isacharsemicolon}{\kern0pt}\ \isaconst{sri{\isacharunderscore}{\kern0pt}gd}\ \isavar{slt}\ \isavar{sR}\ \isavar{E}\ \isavar{rk}\ \isavar{ar}\ \isavar{r{\isadigit{0}}{\isachardot}{\kern0pt}{\isadigit{0}}}\ \isavar{{\isasymbeta}}\ \isavar{N}\ \isavar{M}\ \isavar{t}{\isacharsemicolon}{\kern0pt}\ \isavar{M}\ {\isasymsubseteq}\ \isavar{N}{\isacharsemicolon}{\kern0pt}\ \isaconst{sri{\isacharunderscore}{\kern0pt}sc}\ \isavar{slt}\ \isavar{sR}\ \isavar{E}\ \isavar{rk}\ \isavar{ar}\ \isavar{r{\isadigit{0}}{\isachardot}{\kern0pt}{\isadigit{0}}}\ \isavar{{\isasymbeta}}\ \isavar{N}\ \isavar{M}\ \isavar{f}\ \isavar{N{\isacharprime}{\kern0pt}}\ \isavar{M{\isacharprime}{\kern0pt}}{\isacharsemicolon}{\kern0pt}\ \isaconst{Syntax{\isacharunderscore}{\kern0pt}Term{\isachardot}{\kern0pt}closed}\ {\isacharparenleft}{\kern0pt}\isavar{sR}\ \isavar{r{\isadigit{0}}{\isachardot}{\kern0pt}{\isadigit{0}}}{\isacharparenright}{\kern0pt}{\isasymrbrakk}\ {\isasymLongrightarrow}\ \isaconst{sri{\isacharunderscore}{\kern0pt}gd}\ \isavar{slt}\ \isavar{sR}\ \isavar{E}\ \isavar{rk}\ \isavar{ar}\ \isavar{r{\isadigit{0}}{\isachardot}{\kern0pt}{\isadigit{0}}}\ \isavar{{\isasymbeta}}\ \isavar{N{\isacharprime}{\kern0pt}}\ \isavar{M{\isacharprime}{\kern0pt}}\ {\isacharparenleft}{\kern0pt}\isavar{f}\ {\isasymdownharpoonleft}\ \isavar{t}{\isacharparenright}{\kern0pt}}%
}%
\SNIP{Hybrids-Paper-Statements:context:ga-false-eq+1-0}{%
\isakeywordONE{context}\isamarkupfalse%
\ ga{\isacharunderscore}{\kern0pt}false{\isacharunderscore}{\kern0pt}eq%
}%
\SNIP{Hybrids-Paper-Statements:thm:ir-false-eqE+8-0}{%
\isakeywordONE{thm}\isamarkupfalse%
\ ir{\isacharunderscore}{\kern0pt}false{\isacharunderscore}{\kern0pt}eqE%
\isanewline%
}%
\SNIP{Hybrids-Paper-Statements:thm:ir-false-eqE+8-1}{%
\isa{{\isasymlbrakk}\isaconst{ga{\isacharunderscore}{\kern0pt}false{\isacharunderscore}{\kern0pt}eq}\ \isavar{entails}\ \isavar{trm{\isadigit{0}}{\isachardot}{\kern0pt}{\isadigit{0}}}\ \isavar{trmSuc}\ \isavar{trmEq}\ \isavar{trmNeg}{\isacharsemicolon}{\kern0pt}\ \isavar{entails}\ \isavar{{\isasymGamma}}\ {\isacharparenleft}{\kern0pt}\isavar{trmEq}\ \isavar{a}\ {\isacharparenleft}{\kern0pt}\isaconst{trm{\isacharunderscore}{\kern0pt}nat{\isacharunderscore}{\kern0pt}cons{\isachardot}{\kern0pt}trm{\isacharunderscore}{\kern0pt}num}\ \isavar{trm{\isadigit{0}}{\isachardot}{\kern0pt}{\isadigit{0}}}\ \isavar{trmSuc}\ {\isadigit{0}}{\isacharparenright}{\kern0pt}{\isacharparenright}{\kern0pt}{\isasymrbrakk}\ {\isasymLongrightarrow}\ \isavar{entails}\ \isavar{{\isasymGamma}}\ {\isacharparenleft}{\kern0pt}\isavar{trmNeg}\ \isavar{a}{\isacharparenright}{\kern0pt}}%
}%
\SNIP{Hybrids-Paper-Statements:thm:ir-false-eqI+8-0}{%
\isakeywordONE{thm}\isamarkupfalse%
\ ir{\isacharunderscore}{\kern0pt}false{\isacharunderscore}{\kern0pt}eqI%
\isanewline%
}%
\SNIP{Hybrids-Paper-Statements:thm:ir-false-eqI+8-1}{%
\isa{{\isasymlbrakk}\isaconst{ga{\isacharunderscore}{\kern0pt}false{\isacharunderscore}{\kern0pt}eq}\ \isavar{entails}\ \isavar{trm{\isadigit{0}}{\isachardot}{\kern0pt}{\isadigit{0}}}\ \isavar{trmSuc}\ \isavar{trmEq}\ \isavar{trmNeg}{\isacharsemicolon}{\kern0pt}\ \isavar{entails}\ \isavar{{\isasymGamma}}\ {\isacharparenleft}{\kern0pt}\isavar{trmNeg}\ \isavar{a}{\isacharparenright}{\kern0pt}{\isasymrbrakk}\ {\isasymLongrightarrow}\ \isavar{entails}\ \isavar{{\isasymGamma}}\ {\isacharparenleft}{\kern0pt}\isavar{trmEq}\ \isavar{a}\ {\isacharparenleft}{\kern0pt}\isaconst{trm{\isacharunderscore}{\kern0pt}nat{\isacharunderscore}{\kern0pt}cons{\isachardot}{\kern0pt}trm{\isacharunderscore}{\kern0pt}num}\ \isavar{trm{\isadigit{0}}{\isachardot}{\kern0pt}{\isadigit{0}}}\ \isavar{trmSuc}\ {\isadigit{0}}{\isacharparenright}{\kern0pt}{\isacharparenright}{\kern0pt}}%
}%
\SNIP{Hybrids-Paper-Statements:context:gcalc+4-0}{%
\isakeywordONE{context}\isamarkupfalse%
\ gcalc%
}%
\SNIP{Hybrids-Paper-Statements:thm:ir-false-eqE+9-0}{%
\isakeywordONE{thm}\isamarkupfalse%
\ ir{\isacharunderscore}{\kern0pt}false{\isacharunderscore}{\kern0pt}eqE%
\isanewline%
}%
\SNIP{Hybrids-Paper-Statements:thm:ir-false-eqE+9-1}{%
\isa{{\isasymlbrakk}\isaconst{gcalc}\ \isavar{ent}{\isacharsemicolon}{\kern0pt}\ \isavar{ent}\ \isavar{{\isasymGamma}}\ {\isacharparenleft}{\kern0pt}\isavar{a}\ \isactrlbold {\isacharequal}{\kern0pt}\ \isactrlbold n{\isadigit{0}}{\isacharparenright}{\kern0pt}{\isasymrbrakk}\ {\isasymLongrightarrow}\ \isavar{ent}\ \isavar{{\isasymGamma}}\ {\isacharparenleft}{\kern0pt}\isactrlbold {\isasymnot}\isavar{a}{\isacharparenright}{\kern0pt}}%
}%
\SNIP{Hybrids-Paper-Statements:thm:ir-false-eqI+9-0}{%
\isakeywordONE{thm}\isamarkupfalse%
\ ir{\isacharunderscore}{\kern0pt}false{\isacharunderscore}{\kern0pt}eqI%
\isanewline%
}%
\SNIP{Hybrids-Paper-Statements:thm:ir-false-eqI+9-1}{%
\isa{{\isasymlbrakk}\isaconst{gcalc}\ \isavar{ent}{\isacharsemicolon}{\kern0pt}\ \isavar{ent}\ \isavar{{\isasymGamma}}\ {\isacharparenleft}{\kern0pt}\isactrlbold {\isasymnot}\isavar{a}{\isacharparenright}{\kern0pt}{\isasymrbrakk}\ {\isasymLongrightarrow}\ \isavar{ent}\ \isavar{{\isasymGamma}}\ {\isacharparenleft}{\kern0pt}\isavar{a}\ \isactrlbold {\isacharequal}{\kern0pt}\ \isactrlbold n{\isadigit{0}}{\isacharparenright}{\kern0pt}}%
}%
\SNIP{Hybrids-Paper-Statements:thm:ir-impI1+5-0}{%
\isakeywordONE{thm}\isamarkupfalse%
\ ir{\isacharunderscore}{\kern0pt}impI{\isadigit{1}}%
\isanewline%
}%
\SNIP{Hybrids-Paper-Statements:thm:ir-impI1+5-1}{%
\isa{{\isasymlbrakk}\isaconst{gcalc}\ \isavar{ent}{\isacharsemicolon}{\kern0pt}\ \isavar{ent}\ \isavar{{\isasymGamma}}\ {\isacharparenleft}{\kern0pt}\isactrlbold {\isasymnot}\isavar{a}{\isacharparenright}{\kern0pt}{\isacharsemicolon}{\kern0pt}\ \isaconst{wft}\ \isavar{c}{\isasymrbrakk}\ {\isasymLongrightarrow}\ \isavar{ent}\ \isavar{{\isasymGamma}}\ {\isacharparenleft}{\kern0pt}\isavar{a}\ \isactrlbold {\isasymlongrightarrow}\ \isavar{c}{\isacharparenright}{\kern0pt}}%
}%
\SNIP{Hybrids-Paper-Statements:thm:ir-impI2+5-0}{%
\isakeywordONE{thm}\isamarkupfalse%
\ ir{\isacharunderscore}{\kern0pt}impI{\isadigit{2}}%
\isanewline%
}%
\SNIP{Hybrids-Paper-Statements:thm:ir-impI2+5-1}{%
\isa{{\isasymlbrakk}\isaconst{gcalc}\ \isavar{ent}{\isacharsemicolon}{\kern0pt}\ \isavar{ent}\ \isavar{{\isasymGamma}}\ \isavar{c}{\isacharsemicolon}{\kern0pt}\ \isaconst{wft}\ \isavar{a}{\isasymrbrakk}\ {\isasymLongrightarrow}\ \isavar{ent}\ \isavar{{\isasymGamma}}\ {\isacharparenleft}{\kern0pt}\isavar{a}\ \isactrlbold {\isasymlongrightarrow}\ \isavar{c}{\isacharparenright}{\kern0pt}}%
}%
\SNIP{Hybrids-Paper-Statements:context:gcalc-sig+2-0}{%
\isakeywordONE{context}\isamarkupfalse%
\ gcalc{\isacharunderscore}{\kern0pt}sig%
}%
\SNIP{Hybrids-Paper-Statements:thm:ir-false-eqE+10-0}{%
\isakeywordONE{thm}\isamarkupfalse%
\ ir{\isacharunderscore}{\kern0pt}false{\isacharunderscore}{\kern0pt}eqE%
\isanewline%
}%
\SNIP{Hybrids-Paper-Statements:thm:ir-false-eqE+10-1}{%
\isa{{\isasymlbrakk}\isaconst{gcalc{\isacharunderscore}{\kern0pt}sig}\ \isavar{W}\ \isavar{HS}\ \isavar{ent}{\isacharsemicolon}{\kern0pt}\ \isavar{ent}\ \isavar{{\isasymGamma}}\ {\isacharparenleft}{\kern0pt}\isavar{a}\ \isactrlbold {\isacharequal}{\kern0pt}\ \isactrlbold n{\isadigit{0}}{\isacharparenright}{\kern0pt}{\isasymrbrakk}\ {\isasymLongrightarrow}\ \isavar{ent}\ \isavar{{\isasymGamma}}\ {\isacharparenleft}{\kern0pt}\isactrlbold {\isasymnot}\isavar{a}{\isacharparenright}{\kern0pt}}%
}%
\SNIP{Hybrids-Paper-Statements:thm:ir-false-eqI+10-0}{%
\isakeywordONE{thm}\isamarkupfalse%
\ ir{\isacharunderscore}{\kern0pt}false{\isacharunderscore}{\kern0pt}eqI%
\isanewline%
}%
\SNIP{Hybrids-Paper-Statements:thm:ir-false-eqI+10-1}{%
\isa{{\isasymlbrakk}\isaconst{gcalc{\isacharunderscore}{\kern0pt}sig}\ \isavar{W}\ \isavar{HS}\ \isavar{ent}{\isacharsemicolon}{\kern0pt}\ \isavar{ent}\ \isavar{{\isasymGamma}}\ {\isacharparenleft}{\kern0pt}\isactrlbold {\isasymnot}\isavar{a}{\isacharparenright}{\kern0pt}{\isasymrbrakk}\ {\isasymLongrightarrow}\ \isavar{ent}\ \isavar{{\isasymGamma}}\ {\isacharparenleft}{\kern0pt}\isavar{a}\ \isactrlbold {\isacharequal}{\kern0pt}\ \isactrlbold n{\isadigit{0}}{\isacharparenright}{\kern0pt}}%
}%
\SNIP{Hybrids-Paper-Statements:thm:ir-impI1+6-0}{%
\isakeywordONE{thm}\isamarkupfalse%
\ ir{\isacharunderscore}{\kern0pt}impI{\isadigit{1}}%
\isanewline%
}%
\SNIP{Hybrids-Paper-Statements:thm:ir-impI1+6-1}{%
\isa{{\isasymlbrakk}\isaconst{gcalc{\isacharunderscore}{\kern0pt}sig}\ \isavar{W}\ \isavar{HS}\ \isavar{ent}{\isacharsemicolon}{\kern0pt}\ \isavar{ent}\ \isavar{{\isasymGamma}}\ {\isacharparenleft}{\kern0pt}\isactrlbold {\isasymnot}\isavar{a}{\isacharparenright}{\kern0pt}{\isacharsemicolon}{\kern0pt}\ \isavar{W}\ \isavar{c}{\isasymrbrakk}\ {\isasymLongrightarrow}\ \isavar{ent}\ \isavar{{\isasymGamma}}\ {\isacharparenleft}{\kern0pt}\isavar{a}\ \isactrlbold {\isasymlongrightarrow}\ \isavar{c}{\isacharparenright}{\kern0pt}}%
}%
\SNIP{Hybrids-Paper-Statements:thm:ir-impI2+6-0}{%
\isakeywordONE{thm}\isamarkupfalse%
\ ir{\isacharunderscore}{\kern0pt}impI{\isadigit{2}}%
\isanewline%
}%
\SNIP{Hybrids-Paper-Statements:thm:ir-impI2+6-1}{%
\isa{{\isasymlbrakk}\isaconst{gcalc{\isacharunderscore}{\kern0pt}sig}\ \isavar{W}\ \isavar{HS}\ \isavar{ent}{\isacharsemicolon}{\kern0pt}\ \isavar{ent}\ \isavar{{\isasymGamma}}\ \isavar{c}{\isacharsemicolon}{\kern0pt}\ \isavar{W}\ \isavar{a}{\isasymrbrakk}\ {\isasymLongrightarrow}\ \isavar{ent}\ \isavar{{\isasymGamma}}\ {\isacharparenleft}{\kern0pt}\isavar{a}\ \isactrlbold {\isasymlongrightarrow}\ \isavar{c}{\isacharparenright}{\kern0pt}}%
}%
\SNIP{Hybrids-Paper-Statements:context:pga+2-0}{%
\isakeywordONE{context}\isamarkupfalse%
\ pga%
}%
\SNIP{Hybrids-Paper-Statements:thm:ir-false-eqE+11-0}{%
\isakeywordONE{thm}\isamarkupfalse%
\ ir{\isacharunderscore}{\kern0pt}false{\isacharunderscore}{\kern0pt}eqE%
\isanewline%
}%
\SNIP{Hybrids-Paper-Statements:thm:ir-false-eqE+11-1}{%
\isa{\isavar{{\isasymGamma}}\ {\isasymturnstile}\ \isavar{a}\ \isactrlbold {\isacharequal}{\kern0pt}\ \isactrlbold n{\isadigit{0}}\ {\isasymLongrightarrow}\ \isavar{{\isasymGamma}}\ {\isasymturnstile}\ \isactrlbold {\isasymnot}\isavar{a}}%
}%
\SNIP{Hybrids-Paper-Statements:thm:ir-false-eqI+11-0}{%
\isakeywordONE{thm}\isamarkupfalse%
\ ir{\isacharunderscore}{\kern0pt}false{\isacharunderscore}{\kern0pt}eqI%
\isanewline%
}%
\SNIP{Hybrids-Paper-Statements:thm:ir-false-eqI+11-1}{%
\isa{\isavar{{\isasymGamma}}\ {\isasymturnstile}\ \isactrlbold {\isasymnot}\isavar{a}\ {\isasymLongrightarrow}\ \isavar{{\isasymGamma}}\ {\isasymturnstile}\ \isavar{a}\ \isactrlbold {\isacharequal}{\kern0pt}\ \isactrlbold n{\isadigit{0}}}%
}%
\SNIP{Hybrids-Paper-Statements:thm:n2pr-trmNegI+3-0}{%
\isakeywordONE{thm}\isamarkupfalse%
\ n{\isadigit{2}}pr{\isacharunderscore}{\kern0pt}trmNegI%
\isanewline%
}%
\SNIP{Hybrids-Paper-Statements:thm:n2pr-trmNegI+3-1}{%
\isa{\isaconst{n{\isadigit{2}}pr}\ {\isacharparenleft}{\kern0pt}{\isasymlambda}\isabound{x}\ \isabound{y}{\isachardot}{\kern0pt}\ {\isasymlbrace}\isavar{a}\ \isabound{x}\ \isabound{y}{\isasymrbrace}{\isacharparenright}{\kern0pt}\ {\isasymLongrightarrow}\ \isaconst{n{\isadigit{2}}pr}\ {\isacharparenleft}{\kern0pt}{\isasymlambda}\isabound{x}\ \isabound{y}{\isachardot}{\kern0pt}\ {\isasymlbrace}\isactrlbold {\isasymnot}\isavar{a}\ \isabound{x}\ \isabound{y}{\isasymrbrace}{\isacharparenright}{\kern0pt}}%
}%
\SNIP{Hybrids-Paper-Statements:context:gd-imp+1-0}{%
\isakeywordONE{context}\isamarkupfalse%
\ gd{\isacharunderscore}{\kern0pt}imp%
}%
\SNIP{Hybrids-Paper-Statements:thm:ir-impI1+7-0}{%
\isakeywordONE{thm}\isamarkupfalse%
\ ir{\isacharunderscore}{\kern0pt}impI{\isadigit{1}}%
\isanewline%
}%
\SNIP{Hybrids-Paper-Statements:thm:ir-impI1+7-1}{%
\isa{{\isasymlbrakk}\isaconst{gd{\isacharunderscore}{\kern0pt}imp}\ \isavar{wff}\ \isavar{entails}\ \isavar{trmTypeTrue}\ \isavar{trmTypeFalse}\ \isavar{trmImp}{\isacharsemicolon}{\kern0pt}\ \isavar{entails}\ \isavar{{\isasymGamma}}\ {\isacharparenleft}{\kern0pt}\isavar{trmTypeFalse}\ \isavar{a}{\isacharparenright}{\kern0pt}{\isacharsemicolon}{\kern0pt}\ \isavar{wff}\ \isavar{b}{\isasymrbrakk}\ {\isasymLongrightarrow}\ \isavar{entails}\ \isavar{{\isasymGamma}}\ {\isacharparenleft}{\kern0pt}\isavar{trmTypeTrue}\ {\isacharparenleft}{\kern0pt}\isavar{trmImp}\ \isavar{a}\ \isavar{b}{\isacharparenright}{\kern0pt}{\isacharparenright}{\kern0pt}}%
}%
\SNIP{Hybrids-Paper-Statements:thm:ir-impI2+7-0}{%
\isakeywordONE{thm}\isamarkupfalse%
\ ir{\isacharunderscore}{\kern0pt}impI{\isadigit{2}}%
\isanewline%
}%
\SNIP{Hybrids-Paper-Statements:thm:ir-impI2+7-1}{%
\isa{{\isasymlbrakk}\isaconst{gd{\isacharunderscore}{\kern0pt}imp}\ \isavar{wff}\ \isavar{entails}\ \isavar{trmTypeTrue}\ \isavar{trmTypeFalse}\ \isavar{trmImp}{\isacharsemicolon}{\kern0pt}\ \isavar{entails}\ \isavar{{\isasymGamma}}\ {\isacharparenleft}{\kern0pt}\isavar{trmTypeTrue}\ \isavar{b}{\isacharparenright}{\kern0pt}{\isacharsemicolon}{\kern0pt}\ \isavar{wff}\ \isavar{a}{\isasymrbrakk}\ {\isasymLongrightarrow}\ \isavar{entails}\ \isavar{{\isasymGamma}}\ {\isacharparenleft}{\kern0pt}\isavar{trmTypeTrue}\ {\isacharparenleft}{\kern0pt}\isavar{trmImp}\ \isavar{a}\ \isavar{b}{\isacharparenright}{\kern0pt}{\isacharparenright}{\kern0pt}}%
}%
\SNIP{Hybrids-Paper-Statements:setup:8aee8f4e5871446c+5-0-0}{%
hps{\isacharunderscore}{\kern0pt}prefer\ {\isacharbrackleft}{\kern0pt}{\isachardoublequote}{\kern0pt}gma{\isacharunderscore}{\kern0pt}ex{\isacharunderscore}{\kern0pt}A{\isadigit{0}}{\isachardoublequote}{\kern0pt}{\isacharcomma}{\kern0pt}\ {\isachardoublequote}{\kern0pt}gpg{\isacharunderscore}{\kern0pt}ctl{\isacharunderscore}{\kern0pt}idf{\isachardoublequote}{\kern0pt}{\isacharcomma}{\kern0pt}\ {\isachardoublequote}{\kern0pt}gpg{\isacharunderscore}{\kern0pt}ctl{\isacharunderscore}{\kern0pt}PiNN{\isachardoublequote}{\kern0pt}{\isacharbrackright}{\kern0pt}%
}%
\SNIP{Hybrids-Paper-Statements:setup:8aee8f4e5871446c+5-0}{%
\isakeywordONE{setup}\isamarkupfalse%
\ {\Cartouche{Hybrids-Paper-Statements:setup:8aee8f4e5871446c+5}{0}{0}}%
\endisatagML
{\isafoldML}%
\isadelimML%
}%
\SNIP{Hybrids-Paper-Statements:context:fo-struct-nind+1-0}{%
\isakeywordONE{context}\isamarkupfalse%
\ fo{\isacharunderscore}{\kern0pt}struct{\isacharunderscore}{\kern0pt}nind%
}%
\SNIP{Hybrids-Paper-Statements:thm:At-dec+1-0}{%
\isakeywordONE{thm}\isamarkupfalse%
\ At{\isacharunderscore}{\kern0pt}dec%
\isanewline%
}%
\SNIP{Hybrids-Paper-Statements:thm:At-dec+1-1}{%
\isa{{\isasymlbrakk}\isaconst{fo{\isacharunderscore}{\kern0pt}struct{\isacharunderscore}{\kern0pt}nind}\ \isavar{W}\ \isavar{HS}\ \isavar{ent}\ \isavar{Dm}\ \isavar{Eq}\ \isavar{Qf}\ \isavar{Ep}\ \isavar{ehC}\ \isavar{etC}\ \isavar{E{\isadigit{0}}{\isachardot}{\kern0pt}{\isadigit{0}}}\ \isavar{Cn}\ \isavar{At}{\isacharsemicolon}{\kern0pt}\ \isaconst{wfcW}\ \isavar{W}\ \isavar{{\isasymGamma}}{\isacharsemicolon}{\kern0pt}\ \isavar{ent}\ \isavar{{\isasymGamma}}\ {\isacharparenleft}{\kern0pt}\isavar{c}\ \isactrlbold N{\isacharparenright}{\kern0pt}{\isacharsemicolon}{\kern0pt}\ \isaconst{wft}\ \isavar{c}{\isacharsemicolon}{\kern0pt}\ \isavar{ent}\ \isavar{{\isasymGamma}}\ {\isacharparenleft}{\kern0pt}\isavar{Dm}\ \isavar{e}{\isacharparenright}{\kern0pt}{\isasymrbrakk}\ {\isasymLongrightarrow}\ \isavar{ent}\ \isavar{{\isasymGamma}}\ {\isacharparenleft}{\kern0pt}\isavar{At}\ \isavar{c}\ \isavar{e}\ \isactrlbold B{\isacharparenright}{\kern0pt}}%
}%
\SNIP{Hybrids-Paper-Statements:thm:Q-dec+1-0}{%
\isakeywordONE{thm}\isamarkupfalse%
\ Q{\isacharunderscore}{\kern0pt}dec%
\isanewline%
}%
\SNIP{Hybrids-Paper-Statements:thm:Q-dec+1-1}{%
\isa{{\isasymlbrakk}\isaconst{fo{\isacharunderscore}{\kern0pt}struct{\isacharunderscore}{\kern0pt}nind}\ \isavar{W}\ \isavar{HS}\ \isavar{ent}\ \isavar{Dm}\ \isavar{Eq}\ \isavar{Qf}\ \isavar{Ep}\ \isavar{ehC}\ \isavar{etC}\ \isavar{E{\isadigit{0}}{\isachardot}{\kern0pt}{\isadigit{0}}}\ \isavar{Cn}\ \isavar{At}{\isacharsemicolon}{\kern0pt}\ \isavar{ent}\ \isavar{{\isasymGamma}}\ {\isacharparenleft}{\kern0pt}\isavar{Qf}\ {\isacharparenleft}{\kern0pt}\isactrlbold {\isasymlambda}{\isacharparenleft}{\kern0pt}{\isacharparenleft}{\kern0pt}{\isasymupharpoonleft}\isavar{f}{\isacharparenright}{\kern0pt}\ \isactrlbold {\isasymcdot}\ \isactrlbold v\isactrlsub {\isadigit{0}}\ \isactrlbold B{\isacharparenright}{\kern0pt}{\isacharparenright}{\kern0pt}{\isacharparenright}{\kern0pt}{\isasymrbrakk}\ {\isasymLongrightarrow}\ \isavar{ent}\ \isavar{{\isasymGamma}}\ {\isacharparenleft}{\kern0pt}\isavar{Qf}\ \isavar{f}\ \isactrlbold B{\isacharparenright}{\kern0pt}}%
}%
\SNIP{Hybrids-Paper-Statements:thm:cz-NT-E+1-0}{%
\isakeywordONE{thm}\isamarkupfalse%
\ cz{\isacharunderscore}{\kern0pt}NT{\isacharunderscore}{\kern0pt}E%
\isanewline%
}%
\SNIP{Hybrids-Paper-Statements:thm:cz-NT-E+1-1}{%
\isa{{\isasymlbrakk}\isaconst{fo{\isacharunderscore}{\kern0pt}struct{\isacharunderscore}{\kern0pt}nind}\ \isavar{W}\ \isavar{HS}\ \isavar{ent}\ \isavar{Dm}\ \isavar{Eq}\ \isavar{Qf}\ \isavar{Ep}\ \isavar{ehC}\ \isavar{etC}\ \isavar{E{\isadigit{0}}{\isachardot}{\kern0pt}{\isadigit{0}}}\ \isavar{Cn}\ \isavar{At}{\isacharsemicolon}{\kern0pt}\ \isavar{ent}\ \isavar{{\isasymGamma}}\ {\isacharparenleft}{\kern0pt}\isaconst{fo{\isacharunderscore}{\kern0pt}struct{\isachardot}{\kern0pt}cz{\isacharunderscore}{\kern0pt}NT}\ \isavar{Qf}\ \isavar{Ep}\ \isavar{At}\ \isactrlbold {\isasymcdot}\ \isavar{j}{\isacharparenright}{\kern0pt}{\isacharsemicolon}{\kern0pt}\ \isaconst{wft}\ \isavar{j}{\isacharsemicolon}{\kern0pt}\ \isavar{ent}\ \isavar{{\isasymGamma}}\ {\isacharparenleft}{\kern0pt}\isavar{Dm}\ \isavar{e}{\isacharparenright}{\kern0pt}{\isacharsemicolon}{\kern0pt}\ \isavar{ent}\ \isavar{{\isasymGamma}}\ {\isacharparenleft}{\kern0pt}\isaconst{fo{\isacharunderscore}{\kern0pt}struct{\isachardot}{\kern0pt}cz{\isacharunderscore}{\kern0pt}SatL}\ \isavar{Qf}\ \isavar{Ep}\ \isavar{At}\ {\isacharparenleft}{\kern0pt}\isaconst{rga{\isachardot}{\kern0pt}cpFst}\ \isavar{j}{\isacharparenright}{\kern0pt}\ \isavar{e}{\isacharparenright}{\kern0pt}{\isasymrbrakk}\ {\isasymLongrightarrow}\ \isavar{ent}\ \isavar{{\isasymGamma}}\ {\isacharparenleft}{\kern0pt}\isaconst{fo{\isacharunderscore}{\kern0pt}struct{\isachardot}{\kern0pt}zsx{\isacharunderscore}{\kern0pt}Sat}\ \isavar{Qf}\ \isavar{Ep}\ \isavar{At}\ {\isacharparenleft}{\kern0pt}\isaconst{rga{\isachardot}{\kern0pt}cpSnd}\ \isavar{j}{\isacharparenright}{\kern0pt}\ \isavar{e}{\isacharparenright}{\kern0pt}}%
}%
\SNIP{Hybrids-Paper-Statements:thm:cz-NT-I+1-0}{%
\isakeywordONE{thm}\isamarkupfalse%
\ cz{\isacharunderscore}{\kern0pt}NT{\isacharunderscore}{\kern0pt}I%
\isanewline%
}%
\SNIP{Hybrids-Paper-Statements:thm:cz-NT-I+1-1}{%
\isa{{\isasymlbrakk}\isaconst{fo{\isacharunderscore}{\kern0pt}struct{\isacharunderscore}{\kern0pt}nind}\ \isavar{W}\ \isavar{HS}\ \isavar{ent}\ \isavar{Dm}\ \isavar{Eq}\ \isavar{Qf}\ \isavar{Ep}\ \isavar{ehC}\ \isavar{etC}\ \isavar{E{\isadigit{0}}{\isachardot}{\kern0pt}{\isadigit{0}}}\ \isavar{Cn}\ \isavar{At}{\isacharsemicolon}{\kern0pt}\ \isaconst{wfcW}\ \isavar{W}\ \isavar{{\isasymGamma}}{\isacharsemicolon}{\kern0pt}\ \isavar{ent}\ \isavar{{\isasymGamma}}\ {\isacharparenleft}{\kern0pt}\isavar{j}\ \isactrlbold N{\isacharparenright}{\kern0pt}{\isacharsemicolon}{\kern0pt}\ \isaconst{wft}\ \isavar{j}{\isacharsemicolon}{\kern0pt}\ {\isasymAnd}\isabound{{\isasymDelta}}\ \isabound{e}{\isachardot}{\kern0pt}\ {\isasymlbrakk}\isaconst{wfcW}\ \isavar{W}\ \isabound{{\isasymDelta}}{\isacharsemicolon}{\kern0pt}\ {\isasymAnd}\isabound{{\isasymphi}}{\isachardot}{\kern0pt}\ \isavar{ent}\ \isavar{{\isasymGamma}}\ \isabound{{\isasymphi}}\ {\isasymLongrightarrow}\ \isavar{ent}\ \isabound{{\isasymDelta}}\ \isabound{{\isasymphi}}{\isacharsemicolon}{\kern0pt}\ \isavar{ent}\ \isabound{{\isasymDelta}}\ {\isacharparenleft}{\kern0pt}\isavar{Dm}\ \isabound{e}{\isacharparenright}{\kern0pt}{\isacharsemicolon}{\kern0pt}\ \isavar{ent}\ \isabound{{\isasymDelta}}\ {\isacharparenleft}{\kern0pt}\isaconst{fo{\isacharunderscore}{\kern0pt}struct{\isachardot}{\kern0pt}cz{\isacharunderscore}{\kern0pt}SatL}\ \isavar{Qf}\ \isavar{Ep}\ \isavar{At}\ {\isacharparenleft}{\kern0pt}\isaconst{rga{\isachardot}{\kern0pt}cpFst}\ \isavar{j}{\isacharparenright}{\kern0pt}\ \isabound{e}{\isacharparenright}{\kern0pt}{\isasymrbrakk}\ {\isasymLongrightarrow}\ \isavar{ent}\ \isabound{{\isasymDelta}}\ {\isacharparenleft}{\kern0pt}\isaconst{fo{\isacharunderscore}{\kern0pt}struct{\isachardot}{\kern0pt}zsx{\isacharunderscore}{\kern0pt}Sat}\ \isavar{Qf}\ \isavar{Ep}\ \isavar{At}\ {\isacharparenleft}{\kern0pt}\isaconst{rga{\isachardot}{\kern0pt}cpSnd}\ \isavar{j}{\isacharparenright}{\kern0pt}\ \isabound{e}{\isacharparenright}{\kern0pt}{\isasymrbrakk}\ {\isasymLongrightarrow}\ \isavar{ent}\ \isavar{{\isasymGamma}}\ {\isacharparenleft}{\kern0pt}\isaconst{fo{\isacharunderscore}{\kern0pt}struct{\isachardot}{\kern0pt}cz{\isacharunderscore}{\kern0pt}NT}\ \isavar{Qf}\ \isavar{Ep}\ \isavar{At}\ \isactrlbold {\isasymcdot}\ \isavar{j}{\isacharparenright}{\kern0pt}}%
}%
\SNIP{Hybrids-Paper-Statements:thm:cz-SatL-dec+1-0}{%
\isakeywordONE{thm}\isamarkupfalse%
\ cz{\isacharunderscore}{\kern0pt}SatL{\isacharunderscore}{\kern0pt}dec%
\isanewline%
}%
\SNIP{Hybrids-Paper-Statements:thm:cz-SatL-dec+1-1}{%
\isa{{\isasymlbrakk}\isaconst{fo{\isacharunderscore}{\kern0pt}struct{\isacharunderscore}{\kern0pt}nind}\ \isavar{W}\ \isavar{HS}\ \isavar{ent}\ \isavar{Dm}\ \isavar{Eq}\ \isavar{Qf}\ \isavar{Ep}\ \isavar{ehC}\ \isavar{etC}\ \isavar{E{\isadigit{0}}{\isachardot}{\kern0pt}{\isadigit{0}}}\ \isavar{Cn}\ \isavar{At}{\isacharsemicolon}{\kern0pt}\ \isaconst{wfcW}\ \isavar{W}\ \isavar{{\isasymGamma}}{\isacharsemicolon}{\kern0pt}\ \isavar{ent}\ \isavar{{\isasymGamma}}\ {\isacharparenleft}{\kern0pt}\isavar{l}\ \isactrlbold N{\isacharparenright}{\kern0pt}{\isacharsemicolon}{\kern0pt}\ \isaconst{wft}\ \isavar{l}{\isacharsemicolon}{\kern0pt}\ \isavar{ent}\ \isavar{{\isasymGamma}}\ {\isacharparenleft}{\kern0pt}\isavar{Dm}\ \isavar{e}{\isacharparenright}{\kern0pt}{\isasymrbrakk}\ {\isasymLongrightarrow}\ \isavar{ent}\ \isavar{{\isasymGamma}}\ {\isacharparenleft}{\kern0pt}\isaconst{fo{\isacharunderscore}{\kern0pt}struct{\isachardot}{\kern0pt}cz{\isacharunderscore}{\kern0pt}SatL}\ \isavar{Qf}\ \isavar{Ep}\ \isavar{At}\ \isavar{l}\ \isavar{e}\ \isactrlbold B{\isacharparenright}{\kern0pt}}%
}%
\SNIP{Hybrids-Paper-Statements:thm:cz-Sat-lem+1-0}{%
\isakeywordONE{thm}\isamarkupfalse%
\ cz{\isacharunderscore}{\kern0pt}Sat{\isacharunderscore}{\kern0pt}lem%
\isanewline%
}%
\SNIP{Hybrids-Paper-Statements:thm:cz-Sat-lem+1-1}{%
\isa{{\isasymlbrakk}\isaconst{fo{\isacharunderscore}{\kern0pt}struct{\isacharunderscore}{\kern0pt}nind}\ \isavar{W}\ \isavar{HS}\ \isavar{ent}\ \isavar{Dm}\ \isavar{Eq}\ \isavar{Qf}\ \isavar{Ep}\ \isavar{ehC}\ \isavar{etC}\ \isavar{E{\isadigit{0}}{\isachardot}{\kern0pt}{\isadigit{0}}}\ \isavar{Cn}\ \isavar{At}{\isacharsemicolon}{\kern0pt}\ \isaconst{wfcW}\ \isavar{W}\ \isavar{{\isasymGamma}}{\isacharsemicolon}{\kern0pt}\ \isavar{ent}\ \isavar{{\isasymGamma}}\ {\isacharparenleft}{\kern0pt}\isavar{c}\ \isactrlbold N{\isacharparenright}{\kern0pt}{\isacharsemicolon}{\kern0pt}\ \isaconst{wft}\ \isavar{c}{\isacharsemicolon}{\kern0pt}\ \isavar{ent}\ \isavar{{\isasymGamma}}\ {\isacharparenleft}{\kern0pt}\isavar{Dm}\ \isavar{e}{\isacharparenright}{\kern0pt}{\isasymrbrakk}\ {\isasymLongrightarrow}\ \isavar{ent}\ \isavar{{\isasymGamma}}\ {\isacharparenleft}{\kern0pt}\isaconst{fo{\isacharunderscore}{\kern0pt}struct{\isachardot}{\kern0pt}zsx{\isacharunderscore}{\kern0pt}Sat}\ \isavar{Qf}\ \isavar{Ep}\ \isavar{At}\ {\isacharparenleft}{\kern0pt}\isaconst{rga{\isachardot}{\kern0pt}mkOrS}\ \isavar{c}\ {\isacharparenleft}{\kern0pt}\isaconst{rga{\isachardot}{\kern0pt}mkNegS}\ \isavar{c}{\isacharparenright}{\kern0pt}{\isacharparenright}{\kern0pt}\ \isavar{e}{\isacharparenright}{\kern0pt}}%
}%
\SNIP{Hybrids-Paper-Statements:thm:cz-arm-disjE+1-0}{%
\isakeywordONE{thm}\isamarkupfalse%
\ cz{\isacharunderscore}{\kern0pt}arm{\isacharunderscore}{\kern0pt}disjE%
\isanewline%
}%
\SNIP{Hybrids-Paper-Statements:thm:cz-arm-disjE+1-1}{%
\isa{\isaconst{fo{\isacharunderscore}{\kern0pt}struct{\isacharunderscore}{\kern0pt}nind}\ \isavar{W}\ \isavar{HS}\ \isavar{ent}\ \isavar{Dm}\ \isavar{Eq}\ \isavar{Qf}\ \isavar{Ep}\ \isavar{ehC}\ \isavar{etC}\ \isavar{E{\isadigit{0}}{\isachardot}{\kern0pt}{\isadigit{0}}}\ \isavar{Cn}\ \isavar{At}\ {\isasymLongrightarrow}\ {\isasymforall}\isabound{{\isasymDelta}}\ \isabound{k}{\isachardot}{\kern0pt}\ \isaconst{wfcW}\ \isavar{W}\ \isabound{{\isasymDelta}}\ {\isasymlongrightarrow}\ {\isacharparenleft}{\kern0pt}{\isasymforall}\isabound{{\isasymphi}}{\isachardot}{\kern0pt}\ \isavar{ent}\ \isavar{Gk}\ \isabound{{\isasymphi}}\ {\isasymlongrightarrow}\ \isavar{ent}\ \isabound{{\isasymDelta}}\ \isabound{{\isasymphi}}{\isacharparenright}{\kern0pt}\ {\isasymlongrightarrow}\ \isaconst{wft}\ \isabound{k}\ {\isasymlongrightarrow}\ \isavar{ent}\ \isabound{{\isasymDelta}}\ {\isacharparenleft}{\kern0pt}\isabound{k}\ \isactrlbold N{\isacharparenright}{\kern0pt}\ {\isasymlongrightarrow}\ \isavar{ent}\ \isabound{{\isasymDelta}}\ {\isacharparenleft}{\kern0pt}\isaconst{rga{\isachardot}{\kern0pt}cmp}\ \isaconst{rga{\isachardot}{\kern0pt}cz{\isacharunderscore}{\kern0pt}disjEIdx}\ \isactrlbold {\isasymcdot}\ \isaconst{rga{\isachardot}{\kern0pt}cpPair}\ {\isacharparenleft}{\kern0pt}\isaconst{rga{\isachardot}{\kern0pt}cpSnd}\ \isabound{k}{\isacharparenright}{\kern0pt}\ {\isacharparenleft}{\kern0pt}\isaconst{rga{\isachardot}{\kern0pt}cpFst}\ {\isacharparenleft}{\kern0pt}\isaconst{rga{\isachardot}{\kern0pt}cpFst}\ \isabound{k}{\isacharparenright}{\kern0pt}{\isacharparenright}{\kern0pt}\ \isactrlbold {\isasymcdot}\ \isaconst{rga{\isachardot}{\kern0pt}cpSnd}\ {\isacharparenleft}{\kern0pt}\isaconst{rga{\isachardot}{\kern0pt}cpFst}\ \isabound{k}{\isacharparenright}{\kern0pt}\ \isactrlbold {\isasymnoteq}\ \isactrlbold {\isadigit{0}}{\isacharparenright}{\kern0pt}\ {\isasymlongrightarrow}\ \isavar{ent}\ \isabound{{\isasymDelta}}\ {\isacharparenleft}{\kern0pt}\isaconst{rga{\isachardot}{\kern0pt}ndAllT}\ {\isacharparenleft}{\kern0pt}\isaconst{fo{\isacharunderscore}{\kern0pt}struct{\isachardot}{\kern0pt}cz{\isacharunderscore}{\kern0pt}NT}\ \isavar{Qf}\ \isavar{Ep}\ \isavar{At}{\isacharparenright}{\kern0pt}\ {\isacharparenleft}{\kern0pt}\isaconst{rga{\isachardot}{\kern0pt}cpSnd}\ \isabound{k}{\isacharparenright}{\kern0pt}{\isacharparenright}{\kern0pt}\ {\isasymlongrightarrow}\ \isavar{ent}\ \isabound{{\isasymDelta}}\ {\isacharparenleft}{\kern0pt}\isaconst{rga{\isachardot}{\kern0pt}cmp}\ {\isacharparenleft}{\kern0pt}\isaconst{rga{\isachardot}{\kern0pt}validChkD}\ \isavar{Dt}{\isacharparenright}{\kern0pt}\ \isactrlbold {\isasymcdot}\ {\isacharparenleft}{\kern0pt}\isactrlbold S\ \isabound{k}{\isacharparenright}{\kern0pt}\ \isactrlbold {\isasymcdot}\ {\isacharparenleft}{\kern0pt}\isactrlbold S\ \isabound{k}{\isacharparenright}{\kern0pt}\ \isactrlbold {\isacharequal}{\kern0pt}\ \isactrlbold n\isaconst{Suc}\ {\isadigit{0}}{\isacharparenright}{\kern0pt}\ {\isasymlongrightarrow}\ \isavar{ent}\ \isabound{{\isasymDelta}}\ {\isacharparenleft}{\kern0pt}\isaconst{fo{\isacharunderscore}{\kern0pt}struct{\isachardot}{\kern0pt}cz{\isacharunderscore}{\kern0pt}NT}\ \isavar{Qf}\ \isavar{Ep}\ \isavar{At}\ \isactrlbold {\isasymcdot}\ \isaconst{rga{\isachardot}{\kern0pt}cpFst}\ \isabound{k}{\isacharparenright}{\kern0pt}}%
}%
\SNIP{Hybrids-Paper-Statements:thm:cz-arm-disjI1+1-0}{%
\isakeywordONE{thm}\isamarkupfalse%
\ cz{\isacharunderscore}{\kern0pt}arm{\isacharunderscore}{\kern0pt}disjI{\isadigit{1}}%
\isanewline%
}%
\SNIP{Hybrids-Paper-Statements:thm:cz-arm-disjI1+1-1}{%
\isa{\isaconst{fo{\isacharunderscore}{\kern0pt}struct{\isacharunderscore}{\kern0pt}nind}\ \isavar{W}\ \isavar{HS}\ \isavar{ent}\ \isavar{Dm}\ \isavar{Eq}\ \isavar{Qf}\ \isavar{Ep}\ \isavar{ehC}\ \isavar{etC}\ \isavar{E{\isadigit{0}}{\isachardot}{\kern0pt}{\isadigit{0}}}\ \isavar{Cn}\ \isavar{At}\ {\isasymLongrightarrow}\ {\isasymforall}\isabound{{\isasymDelta}}\ \isabound{k}{\isachardot}{\kern0pt}\ \isaconst{wfcW}\ \isavar{W}\ \isabound{{\isasymDelta}}\ {\isasymlongrightarrow}\ {\isacharparenleft}{\kern0pt}{\isasymforall}\isabound{{\isasymphi}}{\isachardot}{\kern0pt}\ \isavar{ent}\ \isavar{Gk}\ \isabound{{\isasymphi}}\ {\isasymlongrightarrow}\ \isavar{ent}\ \isabound{{\isasymDelta}}\ \isabound{{\isasymphi}}{\isacharparenright}{\kern0pt}\ {\isasymlongrightarrow}\ \isaconst{wft}\ \isabound{k}\ {\isasymlongrightarrow}\ \isavar{ent}\ \isabound{{\isasymDelta}}\ {\isacharparenleft}{\kern0pt}\isabound{k}\ \isactrlbold N{\isacharparenright}{\kern0pt}\ {\isasymlongrightarrow}\ \isavar{ent}\ \isabound{{\isasymDelta}}\ {\isacharparenleft}{\kern0pt}\isaconst{rga{\isachardot}{\kern0pt}cmp}\ \isaconst{rga{\isachardot}{\kern0pt}cz{\isacharunderscore}{\kern0pt}disjI{\isadigit{1}}Idx}\ \isactrlbold {\isasymcdot}\ \isaconst{rga{\isachardot}{\kern0pt}cpPair}\ {\isacharparenleft}{\kern0pt}\isaconst{rga{\isachardot}{\kern0pt}cpSnd}\ \isabound{k}{\isacharparenright}{\kern0pt}\ {\isacharparenleft}{\kern0pt}\isaconst{rga{\isachardot}{\kern0pt}cpFst}\ {\isacharparenleft}{\kern0pt}\isaconst{rga{\isachardot}{\kern0pt}cpFst}\ \isabound{k}{\isacharparenright}{\kern0pt}{\isacharparenright}{\kern0pt}\ \isactrlbold {\isasymcdot}\ \isaconst{rga{\isachardot}{\kern0pt}cpSnd}\ {\isacharparenleft}{\kern0pt}\isaconst{rga{\isachardot}{\kern0pt}cpFst}\ \isabound{k}{\isacharparenright}{\kern0pt}\ \isactrlbold {\isasymnoteq}\ \isactrlbold {\isadigit{0}}{\isacharparenright}{\kern0pt}\ {\isasymlongrightarrow}\ \isavar{ent}\ \isabound{{\isasymDelta}}\ {\isacharparenleft}{\kern0pt}\isaconst{rga{\isachardot}{\kern0pt}ndAllT}\ {\isacharparenleft}{\kern0pt}\isaconst{fo{\isacharunderscore}{\kern0pt}struct{\isachardot}{\kern0pt}cz{\isacharunderscore}{\kern0pt}NT}\ \isavar{Qf}\ \isavar{Ep}\ \isavar{At}{\isacharparenright}{\kern0pt}\ {\isacharparenleft}{\kern0pt}\isaconst{rga{\isachardot}{\kern0pt}cpSnd}\ \isabound{k}{\isacharparenright}{\kern0pt}{\isacharparenright}{\kern0pt}\ {\isasymlongrightarrow}\ \isavar{ent}\ \isabound{{\isasymDelta}}\ {\isacharparenleft}{\kern0pt}\isaconst{rga{\isachardot}{\kern0pt}cmp}\ {\isacharparenleft}{\kern0pt}\isaconst{rga{\isachardot}{\kern0pt}validChkD}\ \isavar{Dt}{\isacharparenright}{\kern0pt}\ \isactrlbold {\isasymcdot}\ {\isacharparenleft}{\kern0pt}\isactrlbold S\ \isabound{k}{\isacharparenright}{\kern0pt}\ \isactrlbold {\isasymcdot}\ {\isacharparenleft}{\kern0pt}\isactrlbold S\ \isabound{k}{\isacharparenright}{\kern0pt}\ \isactrlbold {\isacharequal}{\kern0pt}\ \isactrlbold n\isaconst{Suc}\ {\isadigit{0}}{\isacharparenright}{\kern0pt}\ {\isasymlongrightarrow}\ \isavar{ent}\ \isabound{{\isasymDelta}}\ {\isacharparenleft}{\kern0pt}\isaconst{fo{\isacharunderscore}{\kern0pt}struct{\isachardot}{\kern0pt}cz{\isacharunderscore}{\kern0pt}NT}\ \isavar{Qf}\ \isavar{Ep}\ \isavar{At}\ \isactrlbold {\isasymcdot}\ \isaconst{rga{\isachardot}{\kern0pt}cpFst}\ \isabound{k}{\isacharparenright}{\kern0pt}}%
}%
\SNIP{Hybrids-Paper-Statements:thm:cz-arm-disjI2+1-0}{%
\isakeywordONE{thm}\isamarkupfalse%
\ cz{\isacharunderscore}{\kern0pt}arm{\isacharunderscore}{\kern0pt}disjI{\isadigit{2}}%
\isanewline%
}%
\SNIP{Hybrids-Paper-Statements:thm:cz-arm-disjI2+1-1}{%
\isa{\isaconst{fo{\isacharunderscore}{\kern0pt}struct{\isacharunderscore}{\kern0pt}nind}\ \isavar{W}\ \isavar{HS}\ \isavar{ent}\ \isavar{Dm}\ \isavar{Eq}\ \isavar{Qf}\ \isavar{Ep}\ \isavar{ehC}\ \isavar{etC}\ \isavar{E{\isadigit{0}}{\isachardot}{\kern0pt}{\isadigit{0}}}\ \isavar{Cn}\ \isavar{At}\ {\isasymLongrightarrow}\ {\isasymforall}\isabound{{\isasymDelta}}\ \isabound{k}{\isachardot}{\kern0pt}\ \isaconst{wfcW}\ \isavar{W}\ \isabound{{\isasymDelta}}\ {\isasymlongrightarrow}\ {\isacharparenleft}{\kern0pt}{\isasymforall}\isabound{{\isasymphi}}{\isachardot}{\kern0pt}\ \isavar{ent}\ \isavar{Gk}\ \isabound{{\isasymphi}}\ {\isasymlongrightarrow}\ \isavar{ent}\ \isabound{{\isasymDelta}}\ \isabound{{\isasymphi}}{\isacharparenright}{\kern0pt}\ {\isasymlongrightarrow}\ \isaconst{wft}\ \isabound{k}\ {\isasymlongrightarrow}\ \isavar{ent}\ \isabound{{\isasymDelta}}\ {\isacharparenleft}{\kern0pt}\isabound{k}\ \isactrlbold N{\isacharparenright}{\kern0pt}\ {\isasymlongrightarrow}\ \isavar{ent}\ \isabound{{\isasymDelta}}\ {\isacharparenleft}{\kern0pt}\isaconst{rga{\isachardot}{\kern0pt}cmp}\ \isaconst{rga{\isachardot}{\kern0pt}cz{\isacharunderscore}{\kern0pt}disjI{\isadigit{2}}Idx}\ \isactrlbold {\isasymcdot}\ \isaconst{rga{\isachardot}{\kern0pt}cpPair}\ {\isacharparenleft}{\kern0pt}\isaconst{rga{\isachardot}{\kern0pt}cpSnd}\ \isabound{k}{\isacharparenright}{\kern0pt}\ {\isacharparenleft}{\kern0pt}\isaconst{rga{\isachardot}{\kern0pt}cpFst}\ {\isacharparenleft}{\kern0pt}\isaconst{rga{\isachardot}{\kern0pt}cpFst}\ \isabound{k}{\isacharparenright}{\kern0pt}{\isacharparenright}{\kern0pt}\ \isactrlbold {\isasymcdot}\ \isaconst{rga{\isachardot}{\kern0pt}cpSnd}\ {\isacharparenleft}{\kern0pt}\isaconst{rga{\isachardot}{\kern0pt}cpFst}\ \isabound{k}{\isacharparenright}{\kern0pt}\ \isactrlbold {\isasymnoteq}\ \isactrlbold {\isadigit{0}}{\isacharparenright}{\kern0pt}\ {\isasymlongrightarrow}\ \isavar{ent}\ \isabound{{\isasymDelta}}\ {\isacharparenleft}{\kern0pt}\isaconst{rga{\isachardot}{\kern0pt}ndAllT}\ {\isacharparenleft}{\kern0pt}\isaconst{fo{\isacharunderscore}{\kern0pt}struct{\isachardot}{\kern0pt}cz{\isacharunderscore}{\kern0pt}NT}\ \isavar{Qf}\ \isavar{Ep}\ \isavar{At}{\isacharparenright}{\kern0pt}\ {\isacharparenleft}{\kern0pt}\isaconst{rga{\isachardot}{\kern0pt}cpSnd}\ \isabound{k}{\isacharparenright}{\kern0pt}{\isacharparenright}{\kern0pt}\ {\isasymlongrightarrow}\ \isavar{ent}\ \isabound{{\isasymDelta}}\ {\isacharparenleft}{\kern0pt}\isaconst{rga{\isachardot}{\kern0pt}cmp}\ {\isacharparenleft}{\kern0pt}\isaconst{rga{\isachardot}{\kern0pt}validChkD}\ \isavar{Dt}{\isacharparenright}{\kern0pt}\ \isactrlbold {\isasymcdot}\ {\isacharparenleft}{\kern0pt}\isactrlbold S\ \isabound{k}{\isacharparenright}{\kern0pt}\ \isactrlbold {\isasymcdot}\ {\isacharparenleft}{\kern0pt}\isactrlbold S\ \isabound{k}{\isacharparenright}{\kern0pt}\ \isactrlbold {\isacharequal}{\kern0pt}\ \isactrlbold n\isaconst{Suc}\ {\isadigit{0}}{\isacharparenright}{\kern0pt}\ {\isasymlongrightarrow}\ \isavar{ent}\ \isabound{{\isasymDelta}}\ {\isacharparenleft}{\kern0pt}\isaconst{fo{\isacharunderscore}{\kern0pt}struct{\isachardot}{\kern0pt}cz{\isacharunderscore}{\kern0pt}NT}\ \isavar{Qf}\ \isavar{Ep}\ \isavar{At}\ \isactrlbold {\isasymcdot}\ \isaconst{rga{\isachardot}{\kern0pt}cpFst}\ \isabound{k}{\isacharparenright}{\kern0pt}}%
}%
\SNIP{Hybrids-Paper-Statements:thm:cz-arm-dnegE+1-0}{%
\isakeywordONE{thm}\isamarkupfalse%
\ cz{\isacharunderscore}{\kern0pt}arm{\isacharunderscore}{\kern0pt}dnegE%
\isanewline%
}%
\SNIP{Hybrids-Paper-Statements:thm:cz-arm-dnegE+1-1}{%
\isa{\isaconst{fo{\isacharunderscore}{\kern0pt}struct{\isacharunderscore}{\kern0pt}nind}\ \isavar{W}\ \isavar{HS}\ \isavar{ent}\ \isavar{Dm}\ \isavar{Eq}\ \isavar{Qf}\ \isavar{Ep}\ \isavar{ehC}\ \isavar{etC}\ \isavar{E{\isadigit{0}}{\isachardot}{\kern0pt}{\isadigit{0}}}\ \isavar{Cn}\ \isavar{At}\ {\isasymLongrightarrow}\ {\isasymforall}\isabound{{\isasymDelta}}\ \isabound{k}{\isachardot}{\kern0pt}\ \isaconst{wfcW}\ \isavar{W}\ \isabound{{\isasymDelta}}\ {\isasymlongrightarrow}\ {\isacharparenleft}{\kern0pt}{\isasymforall}\isabound{{\isasymphi}}{\isachardot}{\kern0pt}\ \isavar{ent}\ \isavar{Gk}\ \isabound{{\isasymphi}}\ {\isasymlongrightarrow}\ \isavar{ent}\ \isabound{{\isasymDelta}}\ \isabound{{\isasymphi}}{\isacharparenright}{\kern0pt}\ {\isasymlongrightarrow}\ \isaconst{wft}\ \isabound{k}\ {\isasymlongrightarrow}\ \isavar{ent}\ \isabound{{\isasymDelta}}\ {\isacharparenleft}{\kern0pt}\isabound{k}\ \isactrlbold N{\isacharparenright}{\kern0pt}\ {\isasymlongrightarrow}\ \isavar{ent}\ \isabound{{\isasymDelta}}\ {\isacharparenleft}{\kern0pt}\isaconst{rga{\isachardot}{\kern0pt}cmp}\ \isaconst{rga{\isachardot}{\kern0pt}cz{\isacharunderscore}{\kern0pt}dnegEIdx}\ \isactrlbold {\isasymcdot}\ \isaconst{rga{\isachardot}{\kern0pt}cpPair}\ {\isacharparenleft}{\kern0pt}\isaconst{rga{\isachardot}{\kern0pt}cpSnd}\ \isabound{k}{\isacharparenright}{\kern0pt}\ {\isacharparenleft}{\kern0pt}\isaconst{rga{\isachardot}{\kern0pt}cpFst}\ {\isacharparenleft}{\kern0pt}\isaconst{rga{\isachardot}{\kern0pt}cpFst}\ \isabound{k}{\isacharparenright}{\kern0pt}{\isacharparenright}{\kern0pt}\ \isactrlbold {\isasymcdot}\ \isaconst{rga{\isachardot}{\kern0pt}cpSnd}\ {\isacharparenleft}{\kern0pt}\isaconst{rga{\isachardot}{\kern0pt}cpFst}\ \isabound{k}{\isacharparenright}{\kern0pt}\ \isactrlbold {\isasymnoteq}\ \isactrlbold {\isadigit{0}}{\isacharparenright}{\kern0pt}\ {\isasymlongrightarrow}\ \isavar{ent}\ \isabound{{\isasymDelta}}\ {\isacharparenleft}{\kern0pt}\isaconst{rga{\isachardot}{\kern0pt}ndAllT}\ {\isacharparenleft}{\kern0pt}\isaconst{fo{\isacharunderscore}{\kern0pt}struct{\isachardot}{\kern0pt}cz{\isacharunderscore}{\kern0pt}NT}\ \isavar{Qf}\ \isavar{Ep}\ \isavar{At}{\isacharparenright}{\kern0pt}\ {\isacharparenleft}{\kern0pt}\isaconst{rga{\isachardot}{\kern0pt}cpSnd}\ \isabound{k}{\isacharparenright}{\kern0pt}{\isacharparenright}{\kern0pt}\ {\isasymlongrightarrow}\ \isavar{ent}\ \isabound{{\isasymDelta}}\ {\isacharparenleft}{\kern0pt}\isaconst{rga{\isachardot}{\kern0pt}cmp}\ {\isacharparenleft}{\kern0pt}\isaconst{rga{\isachardot}{\kern0pt}validChkD}\ \isavar{Dt}{\isacharparenright}{\kern0pt}\ \isactrlbold {\isasymcdot}\ {\isacharparenleft}{\kern0pt}\isactrlbold S\ \isabound{k}{\isacharparenright}{\kern0pt}\ \isactrlbold {\isasymcdot}\ {\isacharparenleft}{\kern0pt}\isactrlbold S\ \isabound{k}{\isacharparenright}{\kern0pt}\ \isactrlbold {\isacharequal}{\kern0pt}\ \isactrlbold n\isaconst{Suc}\ {\isadigit{0}}{\isacharparenright}{\kern0pt}\ {\isasymlongrightarrow}\ \isavar{ent}\ \isabound{{\isasymDelta}}\ {\isacharparenleft}{\kern0pt}\isaconst{fo{\isacharunderscore}{\kern0pt}struct{\isachardot}{\kern0pt}cz{\isacharunderscore}{\kern0pt}NT}\ \isavar{Qf}\ \isavar{Ep}\ \isavar{At}\ \isactrlbold {\isasymcdot}\ \isaconst{rga{\isachardot}{\kern0pt}cpFst}\ \isabound{k}{\isacharparenright}{\kern0pt}}%
}%
\SNIP{Hybrids-Paper-Statements:thm:cz-arm-hyp+1-0}{%
\isakeywordONE{thm}\isamarkupfalse%
\ cz{\isacharunderscore}{\kern0pt}arm{\isacharunderscore}{\kern0pt}hyp%
\isanewline%
}%
\SNIP{Hybrids-Paper-Statements:thm:cz-arm-hyp+1-1}{%
\isa{\isaconst{fo{\isacharunderscore}{\kern0pt}struct{\isacharunderscore}{\kern0pt}nind}\ \isavar{W}\ \isavar{HS}\ \isavar{ent}\ \isavar{Dm}\ \isavar{Eq}\ \isavar{Qf}\ \isavar{Ep}\ \isavar{ehC}\ \isavar{etC}\ \isavar{E{\isadigit{0}}{\isachardot}{\kern0pt}{\isadigit{0}}}\ \isavar{Cn}\ \isavar{At}\ {\isasymLongrightarrow}\ {\isasymforall}\isabound{{\isasymDelta}}\ \isabound{k}{\isachardot}{\kern0pt}\ \isaconst{wfcW}\ \isavar{W}\ \isabound{{\isasymDelta}}\ {\isasymlongrightarrow}\ {\isacharparenleft}{\kern0pt}{\isasymforall}\isabound{{\isasymphi}}{\isachardot}{\kern0pt}\ \isavar{ent}\ \isavar{Gk}\ \isabound{{\isasymphi}}\ {\isasymlongrightarrow}\ \isavar{ent}\ \isabound{{\isasymDelta}}\ \isabound{{\isasymphi}}{\isacharparenright}{\kern0pt}\ {\isasymlongrightarrow}\ \isaconst{wft}\ \isabound{k}\ {\isasymlongrightarrow}\ \isavar{ent}\ \isabound{{\isasymDelta}}\ {\isacharparenleft}{\kern0pt}\isabound{k}\ \isactrlbold N{\isacharparenright}{\kern0pt}\ {\isasymlongrightarrow}\ \isavar{ent}\ \isabound{{\isasymDelta}}\ {\isacharparenleft}{\kern0pt}\isaconst{rga{\isachardot}{\kern0pt}cmp}\ \isaconst{rga{\isachardot}{\kern0pt}cz{\isacharunderscore}{\kern0pt}hypIdx}\ \isactrlbold {\isasymcdot}\ \isaconst{rga{\isachardot}{\kern0pt}cpPair}\ {\isacharparenleft}{\kern0pt}\isaconst{rga{\isachardot}{\kern0pt}cpSnd}\ \isabound{k}{\isacharparenright}{\kern0pt}\ {\isacharparenleft}{\kern0pt}\isaconst{rga{\isachardot}{\kern0pt}cpFst}\ {\isacharparenleft}{\kern0pt}\isaconst{rga{\isachardot}{\kern0pt}cpFst}\ \isabound{k}{\isacharparenright}{\kern0pt}{\isacharparenright}{\kern0pt}\ \isactrlbold {\isasymcdot}\ \isaconst{rga{\isachardot}{\kern0pt}cpSnd}\ {\isacharparenleft}{\kern0pt}\isaconst{rga{\isachardot}{\kern0pt}cpFst}\ \isabound{k}{\isacharparenright}{\kern0pt}\ \isactrlbold {\isasymnoteq}\ \isactrlbold {\isadigit{0}}{\isacharparenright}{\kern0pt}\ {\isasymlongrightarrow}\ \isavar{ent}\ \isabound{{\isasymDelta}}\ {\isacharparenleft}{\kern0pt}\isaconst{rga{\isachardot}{\kern0pt}ndAllT}\ {\isacharparenleft}{\kern0pt}\isaconst{fo{\isacharunderscore}{\kern0pt}struct{\isachardot}{\kern0pt}cz{\isacharunderscore}{\kern0pt}NT}\ \isavar{Qf}\ \isavar{Ep}\ \isavar{At}{\isacharparenright}{\kern0pt}\ {\isacharparenleft}{\kern0pt}\isaconst{rga{\isachardot}{\kern0pt}cpSnd}\ \isabound{k}{\isacharparenright}{\kern0pt}{\isacharparenright}{\kern0pt}\ {\isasymlongrightarrow}\ \isavar{ent}\ \isabound{{\isasymDelta}}\ {\isacharparenleft}{\kern0pt}\isaconst{rga{\isachardot}{\kern0pt}cmp}\ {\isacharparenleft}{\kern0pt}\isaconst{rga{\isachardot}{\kern0pt}validChkD}\ \isavar{Dt}{\isacharparenright}{\kern0pt}\ \isactrlbold {\isasymcdot}\ {\isacharparenleft}{\kern0pt}\isactrlbold S\ \isabound{k}{\isacharparenright}{\kern0pt}\ \isactrlbold {\isasymcdot}\ {\isacharparenleft}{\kern0pt}\isactrlbold S\ \isabound{k}{\isacharparenright}{\kern0pt}\ \isactrlbold {\isacharequal}{\kern0pt}\ \isactrlbold n\isaconst{Suc}\ {\isadigit{0}}{\isacharparenright}{\kern0pt}\ {\isasymlongrightarrow}\ \isavar{ent}\ \isabound{{\isasymDelta}}\ {\isacharparenleft}{\kern0pt}\isaconst{fo{\isacharunderscore}{\kern0pt}struct{\isachardot}{\kern0pt}cz{\isacharunderscore}{\kern0pt}NT}\ \isavar{Qf}\ \isavar{Ep}\ \isavar{At}\ \isactrlbold {\isasymcdot}\ \isaconst{rga{\isachardot}{\kern0pt}cpFst}\ \isabound{k}{\isacharparenright}{\kern0pt}}%
}%
\SNIP{Hybrids-Paper-Statements:thm:cz-arm-negI+1-0}{%
\isakeywordONE{thm}\isamarkupfalse%
\ cz{\isacharunderscore}{\kern0pt}arm{\isacharunderscore}{\kern0pt}negI%
\isanewline%
}%
\SNIP{Hybrids-Paper-Statements:thm:cz-arm-negI+1-1}{%
\isa{\isaconst{fo{\isacharunderscore}{\kern0pt}struct{\isacharunderscore}{\kern0pt}nind}\ \isavar{W}\ \isavar{HS}\ \isavar{ent}\ \isavar{Dm}\ \isavar{Eq}\ \isavar{Qf}\ \isavar{Ep}\ \isavar{ehC}\ \isavar{etC}\ \isavar{E{\isadigit{0}}{\isachardot}{\kern0pt}{\isadigit{0}}}\ \isavar{Cn}\ \isavar{At}\ {\isasymLongrightarrow}\ {\isasymforall}\isabound{{\isasymDelta}}\ \isabound{k}{\isachardot}{\kern0pt}\ \isaconst{wfcW}\ \isavar{W}\ \isabound{{\isasymDelta}}\ {\isasymlongrightarrow}\ {\isacharparenleft}{\kern0pt}{\isasymforall}\isabound{{\isasymphi}}{\isachardot}{\kern0pt}\ \isavar{ent}\ \isavar{Gk}\ \isabound{{\isasymphi}}\ {\isasymlongrightarrow}\ \isavar{ent}\ \isabound{{\isasymDelta}}\ \isabound{{\isasymphi}}{\isacharparenright}{\kern0pt}\ {\isasymlongrightarrow}\ \isaconst{wft}\ \isabound{k}\ {\isasymlongrightarrow}\ \isavar{ent}\ \isabound{{\isasymDelta}}\ {\isacharparenleft}{\kern0pt}\isabound{k}\ \isactrlbold N{\isacharparenright}{\kern0pt}\ {\isasymlongrightarrow}\ \isavar{ent}\ \isabound{{\isasymDelta}}\ {\isacharparenleft}{\kern0pt}\isaconst{rga{\isachardot}{\kern0pt}cmp}\ \isaconst{rga{\isachardot}{\kern0pt}cz{\isacharunderscore}{\kern0pt}negIIdx}\ \isactrlbold {\isasymcdot}\ \isaconst{rga{\isachardot}{\kern0pt}cpPair}\ {\isacharparenleft}{\kern0pt}\isaconst{rga{\isachardot}{\kern0pt}cpSnd}\ \isabound{k}{\isacharparenright}{\kern0pt}\ {\isacharparenleft}{\kern0pt}\isaconst{rga{\isachardot}{\kern0pt}cpFst}\ {\isacharparenleft}{\kern0pt}\isaconst{rga{\isachardot}{\kern0pt}cpFst}\ \isabound{k}{\isacharparenright}{\kern0pt}{\isacharparenright}{\kern0pt}\ \isactrlbold {\isasymcdot}\ \isaconst{rga{\isachardot}{\kern0pt}cpSnd}\ {\isacharparenleft}{\kern0pt}\isaconst{rga{\isachardot}{\kern0pt}cpFst}\ \isabound{k}{\isacharparenright}{\kern0pt}\ \isactrlbold {\isasymnoteq}\ \isactrlbold {\isadigit{0}}{\isacharparenright}{\kern0pt}\ {\isasymlongrightarrow}\ \isavar{ent}\ \isabound{{\isasymDelta}}\ {\isacharparenleft}{\kern0pt}\isaconst{rga{\isachardot}{\kern0pt}ndAllT}\ {\isacharparenleft}{\kern0pt}\isaconst{fo{\isacharunderscore}{\kern0pt}struct{\isachardot}{\kern0pt}cz{\isacharunderscore}{\kern0pt}NT}\ \isavar{Qf}\ \isavar{Ep}\ \isavar{At}{\isacharparenright}{\kern0pt}\ {\isacharparenleft}{\kern0pt}\isaconst{rga{\isachardot}{\kern0pt}cpSnd}\ \isabound{k}{\isacharparenright}{\kern0pt}{\isacharparenright}{\kern0pt}\ {\isasymlongrightarrow}\ \isavar{ent}\ \isabound{{\isasymDelta}}\ {\isacharparenleft}{\kern0pt}\isaconst{rga{\isachardot}{\kern0pt}cmp}\ {\isacharparenleft}{\kern0pt}\isaconst{rga{\isachardot}{\kern0pt}validChkD}\ \isavar{Dt}{\isacharparenright}{\kern0pt}\ \isactrlbold {\isasymcdot}\ {\isacharparenleft}{\kern0pt}\isactrlbold S\ \isabound{k}{\isacharparenright}{\kern0pt}\ \isactrlbold {\isasymcdot}\ {\isacharparenleft}{\kern0pt}\isactrlbold S\ \isabound{k}{\isacharparenright}{\kern0pt}\ \isactrlbold {\isacharequal}{\kern0pt}\ \isactrlbold n\isaconst{Suc}\ {\isadigit{0}}{\isacharparenright}{\kern0pt}\ {\isasymlongrightarrow}\ \isavar{ent}\ \isabound{{\isasymDelta}}\ {\isacharparenleft}{\kern0pt}\isaconst{fo{\isacharunderscore}{\kern0pt}struct{\isachardot}{\kern0pt}cz{\isacharunderscore}{\kern0pt}NT}\ \isavar{Qf}\ \isavar{Ep}\ \isavar{At}\ \isactrlbold {\isasymcdot}\ \isaconst{rga{\isachardot}{\kern0pt}cpFst}\ \isabound{k}{\isacharparenright}{\kern0pt}}%
}%
\SNIP{Hybrids-Paper-Statements:thm:cz-arm-pay+1-0}{%
\isakeywordONE{thm}\isamarkupfalse%
\ cz{\isacharunderscore}{\kern0pt}arm{\isacharunderscore}{\kern0pt}pay%
\isanewline%
}%
\SNIP{Hybrids-Paper-Statements:thm:cz-arm-pay+1-1}{%
\isa{\isaconst{fo{\isacharunderscore}{\kern0pt}struct{\isacharunderscore}{\kern0pt}nind}\ \isavar{W}\ \isavar{HS}\ \isavar{ent}\ \isavar{Dm}\ \isavar{Eq}\ \isavar{Qf}\ \isavar{Ep}\ \isavar{ehC}\ \isavar{etC}\ \isavar{E{\isadigit{0}}{\isachardot}{\kern0pt}{\isadigit{0}}}\ \isavar{Cn}\ \isavar{At}\ {\isasymLongrightarrow}\ {\isasymforall}\isabound{{\isasymDelta}}\ \isabound{k}{\isachardot}{\kern0pt}\ \isaconst{wfcW}\ \isavar{W}\ \isabound{{\isasymDelta}}\ {\isasymlongrightarrow}\ {\isacharparenleft}{\kern0pt}{\isasymforall}\isabound{{\isasymphi}}{\isachardot}{\kern0pt}\ \isavar{ent}\ \isavar{Gk}\ \isabound{{\isasymphi}}\ {\isasymlongrightarrow}\ \isavar{ent}\ \isabound{{\isasymDelta}}\ \isabound{{\isasymphi}}{\isacharparenright}{\kern0pt}\ {\isasymlongrightarrow}\ \isaconst{wft}\ \isabound{k}\ {\isasymlongrightarrow}\ \isavar{ent}\ \isabound{{\isasymDelta}}\ {\isacharparenleft}{\kern0pt}\isabound{k}\ \isactrlbold N{\isacharparenright}{\kern0pt}\ {\isasymlongrightarrow}\ \isavar{ent}\ \isabound{{\isasymDelta}}\ {\isacharparenleft}{\kern0pt}\isaconst{rga{\isachardot}{\kern0pt}cmp}\ \isaconst{rga{\isachardot}{\kern0pt}cz{\isacharunderscore}{\kern0pt}payIdx}\ \isactrlbold {\isasymcdot}\ \isaconst{rga{\isachardot}{\kern0pt}cpPair}\ {\isacharparenleft}{\kern0pt}\isaconst{rga{\isachardot}{\kern0pt}cpSnd}\ \isabound{k}{\isacharparenright}{\kern0pt}\ {\isacharparenleft}{\kern0pt}\isaconst{rga{\isachardot}{\kern0pt}cpFst}\ {\isacharparenleft}{\kern0pt}\isaconst{rga{\isachardot}{\kern0pt}cpFst}\ \isabound{k}{\isacharparenright}{\kern0pt}{\isacharparenright}{\kern0pt}\ \isactrlbold {\isasymcdot}\ \isaconst{rga{\isachardot}{\kern0pt}cpSnd}\ {\isacharparenleft}{\kern0pt}\isaconst{rga{\isachardot}{\kern0pt}cpFst}\ \isabound{k}{\isacharparenright}{\kern0pt}\ \isactrlbold {\isasymnoteq}\ \isactrlbold {\isadigit{0}}{\isacharparenright}{\kern0pt}\ {\isasymlongrightarrow}\ \isavar{ent}\ \isabound{{\isasymDelta}}\ {\isacharparenleft}{\kern0pt}\isaconst{rga{\isachardot}{\kern0pt}ndAllT}\ {\isacharparenleft}{\kern0pt}\isaconst{fo{\isacharunderscore}{\kern0pt}struct{\isachardot}{\kern0pt}cz{\isacharunderscore}{\kern0pt}NT}\ \isavar{Qf}\ \isavar{Ep}\ \isavar{At}{\isacharparenright}{\kern0pt}\ {\isacharparenleft}{\kern0pt}\isaconst{rga{\isachardot}{\kern0pt}cpSnd}\ \isabound{k}{\isacharparenright}{\kern0pt}{\isacharparenright}{\kern0pt}\ {\isasymlongrightarrow}\ \isavar{ent}\ \isabound{{\isasymDelta}}\ {\isacharparenleft}{\kern0pt}\isaconst{rga{\isachardot}{\kern0pt}cmp}\ {\isacharparenleft}{\kern0pt}\isaconst{rga{\isachardot}{\kern0pt}validChkD}\ \isavar{Dt}{\isacharparenright}{\kern0pt}\ \isactrlbold {\isasymcdot}\ {\isacharparenleft}{\kern0pt}\isactrlbold S\ \isabound{k}{\isacharparenright}{\kern0pt}\ \isactrlbold {\isasymcdot}\ {\isacharparenleft}{\kern0pt}\isactrlbold S\ \isabound{k}{\isacharparenright}{\kern0pt}\ \isactrlbold {\isacharequal}{\kern0pt}\ \isactrlbold n\isaconst{Suc}\ {\isadigit{0}}{\isacharparenright}{\kern0pt}\ {\isasymlongrightarrow}\ \isavar{ent}\ \isabound{{\isasymDelta}}\ {\isacharparenleft}{\kern0pt}\isaconst{fo{\isacharunderscore}{\kern0pt}struct{\isachardot}{\kern0pt}cz{\isacharunderscore}{\kern0pt}NT}\ \isavar{Qf}\ \isavar{Ep}\ \isavar{At}\ \isactrlbold {\isasymcdot}\ \isaconst{rga{\isachardot}{\kern0pt}cpFst}\ \isabound{k}{\isacharparenright}{\kern0pt}}%
}%
\SNIP{Hybrids-Paper-Statements:thm:cz-arm-wk1+1-0}{%
\isakeywordONE{thm}\isamarkupfalse%
\ cz{\isacharunderscore}{\kern0pt}arm{\isacharunderscore}{\kern0pt}wk{\isadigit{1}}%
\isanewline%
}%
\SNIP{Hybrids-Paper-Statements:thm:cz-arm-wk1+1-1}{%
\isa{\isaconst{fo{\isacharunderscore}{\kern0pt}struct{\isacharunderscore}{\kern0pt}nind}\ \isavar{W}\ \isavar{HS}\ \isavar{ent}\ \isavar{Dm}\ \isavar{Eq}\ \isavar{Qf}\ \isavar{Ep}\ \isavar{ehC}\ \isavar{etC}\ \isavar{E{\isadigit{0}}{\isachardot}{\kern0pt}{\isadigit{0}}}\ \isavar{Cn}\ \isavar{At}\ {\isasymLongrightarrow}\ {\isasymforall}\isabound{{\isasymDelta}}\ \isabound{k}{\isachardot}{\kern0pt}\ \isaconst{wfcW}\ \isavar{W}\ \isabound{{\isasymDelta}}\ {\isasymlongrightarrow}\ {\isacharparenleft}{\kern0pt}{\isasymforall}\isabound{{\isasymphi}}{\isachardot}{\kern0pt}\ \isavar{ent}\ \isavar{Gk}\ \isabound{{\isasymphi}}\ {\isasymlongrightarrow}\ \isavar{ent}\ \isabound{{\isasymDelta}}\ \isabound{{\isasymphi}}{\isacharparenright}{\kern0pt}\ {\isasymlongrightarrow}\ \isaconst{wft}\ \isabound{k}\ {\isasymlongrightarrow}\ \isavar{ent}\ \isabound{{\isasymDelta}}\ {\isacharparenleft}{\kern0pt}\isabound{k}\ \isactrlbold N{\isacharparenright}{\kern0pt}\ {\isasymlongrightarrow}\ \isavar{ent}\ \isabound{{\isasymDelta}}\ {\isacharparenleft}{\kern0pt}\isaconst{rga{\isachardot}{\kern0pt}cmp}\ \isaconst{rga{\isachardot}{\kern0pt}cz{\isacharunderscore}{\kern0pt}wk{\isadigit{1}}Idx}\ \isactrlbold {\isasymcdot}\ \isaconst{rga{\isachardot}{\kern0pt}cpPair}\ {\isacharparenleft}{\kern0pt}\isaconst{rga{\isachardot}{\kern0pt}cpSnd}\ \isabound{k}{\isacharparenright}{\kern0pt}\ {\isacharparenleft}{\kern0pt}\isaconst{rga{\isachardot}{\kern0pt}cpFst}\ {\isacharparenleft}{\kern0pt}\isaconst{rga{\isachardot}{\kern0pt}cpFst}\ \isabound{k}{\isacharparenright}{\kern0pt}{\isacharparenright}{\kern0pt}\ \isactrlbold {\isasymcdot}\ \isaconst{rga{\isachardot}{\kern0pt}cpSnd}\ {\isacharparenleft}{\kern0pt}\isaconst{rga{\isachardot}{\kern0pt}cpFst}\ \isabound{k}{\isacharparenright}{\kern0pt}\ \isactrlbold {\isasymnoteq}\ \isactrlbold {\isadigit{0}}{\isacharparenright}{\kern0pt}\ {\isasymlongrightarrow}\ \isavar{ent}\ \isabound{{\isasymDelta}}\ {\isacharparenleft}{\kern0pt}\isaconst{rga{\isachardot}{\kern0pt}ndAllT}\ {\isacharparenleft}{\kern0pt}\isaconst{fo{\isacharunderscore}{\kern0pt}struct{\isachardot}{\kern0pt}cz{\isacharunderscore}{\kern0pt}NT}\ \isavar{Qf}\ \isavar{Ep}\ \isavar{At}{\isacharparenright}{\kern0pt}\ {\isacharparenleft}{\kern0pt}\isaconst{rga{\isachardot}{\kern0pt}cpSnd}\ \isabound{k}{\isacharparenright}{\kern0pt}{\isacharparenright}{\kern0pt}\ {\isasymlongrightarrow}\ \isavar{ent}\ \isabound{{\isasymDelta}}\ {\isacharparenleft}{\kern0pt}\isaconst{rga{\isachardot}{\kern0pt}cmp}\ {\isacharparenleft}{\kern0pt}\isaconst{rga{\isachardot}{\kern0pt}validChkD}\ \isavar{Dt}{\isacharparenright}{\kern0pt}\ \isactrlbold {\isasymcdot}\ {\isacharparenleft}{\kern0pt}\isactrlbold S\ \isabound{k}{\isacharparenright}{\kern0pt}\ \isactrlbold {\isasymcdot}\ {\isacharparenleft}{\kern0pt}\isactrlbold S\ \isabound{k}{\isacharparenright}{\kern0pt}\ \isactrlbold {\isacharequal}{\kern0pt}\ \isactrlbold n\isaconst{Suc}\ {\isadigit{0}}{\isacharparenright}{\kern0pt}\ {\isasymlongrightarrow}\ \isavar{ent}\ \isabound{{\isasymDelta}}\ {\isacharparenleft}{\kern0pt}\isaconst{fo{\isacharunderscore}{\kern0pt}struct{\isachardot}{\kern0pt}cz{\isacharunderscore}{\kern0pt}NT}\ \isavar{Qf}\ \isavar{Ep}\ \isavar{At}\ \isactrlbold {\isasymcdot}\ \isaconst{rga{\isachardot}{\kern0pt}cpFst}\ \isabound{k}{\isacharparenright}{\kern0pt}}%
}%
\SNIP{Hybrids-Paper-Statements:thm:cz-tbl-ConG+1-0}{%
\isakeywordONE{thm}\isamarkupfalse%
\ cz{\isacharunderscore}{\kern0pt}tbl{\isacharunderscore}{\kern0pt}ConG%
\isanewline%
}%
\SNIP{Hybrids-Paper-Statements:thm:cz-tbl-ConG+1-1}{%
\isa{{\isasymlbrakk}\isaconst{fo{\isacharunderscore}{\kern0pt}struct{\isacharunderscore}{\kern0pt}nind}\ \isavar{W}\ \isavar{HS}\ \isavar{ent}\ \isavar{Dm}\ \isavar{Eq}\ \isavar{Qf}\ \isavar{Ep}\ \isavar{ehC}\ \isavar{etC}\ \isavar{E{\isadigit{0}}{\isachardot}{\kern0pt}{\isadigit{0}}}\ \isavar{Cn}\ \isavar{At}{\isacharsemicolon}{\kern0pt}\ {\isasymAnd}\isabound{E}{\isachardot}{\kern0pt}\ \isabound{E}\ {\isasymin}\ \isaconst{set}\ \isavar{Es}\ {\isasymLongrightarrow}\ {\isasymforall}\isabound{{\isasymDelta}}\ \isabound{k}{\isachardot}{\kern0pt}\ \isaconst{wfcW}\ \isavar{W}\ \isabound{{\isasymDelta}}\ {\isasymlongrightarrow}\ {\isacharparenleft}{\kern0pt}{\isasymforall}\isabound{{\isasymphi}}{\isachardot}{\kern0pt}\ \isavar{ent}\ {\isasymemptyset}\ \isabound{{\isasymphi}}\ {\isasymlongrightarrow}\ \isavar{ent}\ \isabound{{\isasymDelta}}\ \isabound{{\isasymphi}}{\isacharparenright}{\kern0pt}\ {\isasymlongrightarrow}\ \isaconst{wft}\ \isabound{k}\ {\isasymlongrightarrow}\ \isavar{ent}\ \isabound{{\isasymDelta}}\ {\isacharparenleft}{\kern0pt}\isabound{k}\ \isactrlbold N{\isacharparenright}{\kern0pt}\ {\isasymlongrightarrow}\ \isavar{ent}\ \isabound{{\isasymDelta}}\ {\isacharparenleft}{\kern0pt}\isaconst{rga{\isachardot}{\kern0pt}cmp}\ \isabound{E}\ \isactrlbold {\isasymcdot}\ \isaconst{rga{\isachardot}{\kern0pt}cpPair}\ {\isacharparenleft}{\kern0pt}\isaconst{rga{\isachardot}{\kern0pt}cpSnd}\ \isabound{k}{\isacharparenright}{\kern0pt}\ {\isacharparenleft}{\kern0pt}\isaconst{rga{\isachardot}{\kern0pt}cpFst}\ {\isacharparenleft}{\kern0pt}\isaconst{rga{\isachardot}{\kern0pt}cpFst}\ \isabound{k}{\isacharparenright}{\kern0pt}{\isacharparenright}{\kern0pt}\ \isactrlbold {\isasymcdot}\ \isaconst{rga{\isachardot}{\kern0pt}cpSnd}\ {\isacharparenleft}{\kern0pt}\isaconst{rga{\isachardot}{\kern0pt}cpFst}\ \isabound{k}{\isacharparenright}{\kern0pt}\ \isactrlbold {\isasymnoteq}\ \isactrlbold {\isadigit{0}}{\isacharparenright}{\kern0pt}\ {\isasymlongrightarrow}\ \isavar{ent}\ \isabound{{\isasymDelta}}\ {\isacharparenleft}{\kern0pt}\isaconst{rga{\isachardot}{\kern0pt}ndAllT}\ {\isacharparenleft}{\kern0pt}\isaconst{fo{\isacharunderscore}{\kern0pt}struct{\isachardot}{\kern0pt}cz{\isacharunderscore}{\kern0pt}NT}\ \isavar{Qf}\ \isavar{Ep}\ \isavar{At}{\isacharparenright}{\kern0pt}\ {\isacharparenleft}{\kern0pt}\isaconst{rga{\isachardot}{\kern0pt}cpSnd}\ \isabound{k}{\isacharparenright}{\kern0pt}{\isacharparenright}{\kern0pt}\ {\isasymlongrightarrow}\ \isavar{ent}\ \isabound{{\isasymDelta}}\ {\isacharparenleft}{\kern0pt}\isaconst{rga{\isachardot}{\kern0pt}cmp}\ {\isacharparenleft}{\kern0pt}\isaconst{rga{\isachardot}{\kern0pt}validChkD}\ {\isacharparenleft}{\kern0pt}\isaconst{rga{\isachardot}{\kern0pt}drvChkIdxG}\ \isavar{Es}{\isacharparenright}{\kern0pt}{\isacharparenright}{\kern0pt}\ \isactrlbold {\isasymcdot}\ {\isacharparenleft}{\kern0pt}\isactrlbold S\ \isabound{k}{\isacharparenright}{\kern0pt}\ \isactrlbold {\isasymcdot}\ {\isacharparenleft}{\kern0pt}\isactrlbold S\ \isabound{k}{\isacharparenright}{\kern0pt}\ \isactrlbold {\isacharequal}{\kern0pt}\ \isactrlbold n\isaconst{Suc}\ {\isadigit{0}}{\isacharparenright}{\kern0pt}\ {\isasymlongrightarrow}\ \isavar{ent}\ \isabound{{\isasymDelta}}\ {\isacharparenleft}{\kern0pt}\isaconst{fo{\isacharunderscore}{\kern0pt}struct{\isachardot}{\kern0pt}cz{\isacharunderscore}{\kern0pt}NT}\ \isavar{Qf}\ \isavar{Ep}\ \isavar{At}\ \isactrlbold {\isasymcdot}\ \isaconst{rga{\isachardot}{\kern0pt}cpFst}\ \isabound{k}{\isacharparenright}{\kern0pt}{\isacharsemicolon}{\kern0pt}\ \isaconst{Syntax{\isacharunderscore}{\kern0pt}Term{\isachardot}{\kern0pt}closed}\ \isavar{bad}{\isacharsemicolon}{\kern0pt}\ \isaconst{wft}\ \isavar{bad}{\isacharsemicolon}{\kern0pt}\ \isavar{ent}\ {\isasymemptyset}\ {\isacharparenleft}{\kern0pt}\isavar{bad}\ \isactrlbold N{\isacharparenright}{\kern0pt}{\isacharsemicolon}{\kern0pt}\ {\isasymAnd}\isabound{{\isasymTheta}}\ \isabound{j}{\isachardot}{\kern0pt}\ {\isasymlbrakk}\isaconst{wfcW}\ \isavar{W}\ \isabound{{\isasymTheta}}{\isacharsemicolon}{\kern0pt}\ {\isasymAnd}\isabound{{\isasymphi}}{\isachardot}{\kern0pt}\ \isavar{ent}\ {\isasymemptyset}\ \isabound{{\isasymphi}}\ {\isasymLongrightarrow}\ \isavar{ent}\ \isabound{{\isasymTheta}}\ \isabound{{\isasymphi}}{\isacharsemicolon}{\kern0pt}\ \isaconst{wft}\ \isabound{j}{\isacharsemicolon}{\kern0pt}\ \isavar{ent}\ \isabound{{\isasymTheta}}\ {\isacharparenleft}{\kern0pt}\isabound{j}\ \isactrlbold N{\isacharparenright}{\kern0pt}{\isacharsemicolon}{\kern0pt}\ \isavar{ent}\ \isabound{{\isasymTheta}}\ {\isacharparenleft}{\kern0pt}\isaconst{rga{\isachardot}{\kern0pt}cmp}\ \isaconst{rga{\isachardot}{\kern0pt}length{\isacharunderscore}{\kern0pt}encIdx}\ \isactrlbold {\isasymcdot}\ \isaconst{rga{\isachardot}{\kern0pt}cpFst}\ \isabound{j}\ \isactrlbold {\isasymcdot}\ \isaconst{rga{\isachardot}{\kern0pt}cpFst}\ \isabound{j}\ \isactrlbold {\isacharequal}{\kern0pt}\ \isactrlbold {\isadigit{0}}{\isacharparenright}{\kern0pt}{\isacharsemicolon}{\kern0pt}\ \isavar{ent}\ \isabound{{\isasymTheta}}\ {\isacharparenleft}{\kern0pt}\isaconst{rga{\isachardot}{\kern0pt}cpSnd}\ \isabound{j}\ \isactrlbold {\isacharequal}{\kern0pt}\ \isavar{bad}{\isacharparenright}{\kern0pt}{\isacharsemicolon}{\kern0pt}\ \isavar{ent}\ \isabound{{\isasymTheta}}\ {\isacharparenleft}{\kern0pt}\isaconst{fo{\isacharunderscore}{\kern0pt}struct{\isachardot}{\kern0pt}cz{\isacharunderscore}{\kern0pt}NT}\ \isavar{Qf}\ \isavar{Ep}\ \isavar{At}\ \isactrlbold {\isasymcdot}\ \isabound{j}{\isacharparenright}{\kern0pt}{\isasymrbrakk}\ {\isasymLongrightarrow}\ \isavar{ent}\ \isabound{{\isasymTheta}}\ {\isacharparenleft}{\kern0pt}\isactrlbold S\ \isactrlbold {\isadigit{0}}\ \isactrlbold {\isacharequal}{\kern0pt}\ \isactrlbold {\isadigit{0}}{\isacharparenright}{\kern0pt}{\isasymrbrakk}\ {\isasymLongrightarrow}\ \isavar{ent}\ {\isasymemptyset}\ {\isacharparenleft}{\kern0pt}\isaconst{rga{\isachardot}{\kern0pt}ConOf}\ {\isacharparenleft}{\kern0pt}\isaconst{rga{\isachardot}{\kern0pt}iChkD}\ {\isacharparenleft}{\kern0pt}\isaconst{rga{\isachardot}{\kern0pt}drvChkIdxG}\ \isavar{Es}{\isacharparenright}{\kern0pt}{\isacharparenright}{\kern0pt}\ \isavar{bad}{\isacharparenright}{\kern0pt}}%
}%
\SNIP{Hybrids-Paper-Statements:thm:zsx-TOT+1-0}{%
\isakeywordONE{thm}\isamarkupfalse%
\ zsx{\isacharunderscore}{\kern0pt}TOT%
\isanewline%
}%
\SNIP{Hybrids-Paper-Statements:thm:zsx-TOT+1-1}{%
\isa{{\isasymlbrakk}\isaconst{fo{\isacharunderscore}{\kern0pt}struct{\isacharunderscore}{\kern0pt}nind}\ \isavar{W}\ \isavar{HS}\ \isavar{ent}\ \isavar{Dm}\ \isavar{Eq}\ \isavar{Qf}\ \isavar{Ep}\ \isavar{ehC}\ \isavar{etC}\ \isavar{E{\isadigit{0}}{\isachardot}{\kern0pt}{\isadigit{0}}}\ \isavar{Cn}\ \isavar{At}{\isacharsemicolon}{\kern0pt}\ \isaconst{wfcW}\ \isavar{W}\ \isavar{{\isasymGamma}}{\isacharsemicolon}{\kern0pt}\ \isavar{ent}\ \isavar{{\isasymGamma}}\ {\isacharparenleft}{\kern0pt}\isavar{c}\ \isactrlbold N{\isacharparenright}{\kern0pt}{\isacharsemicolon}{\kern0pt}\ \isaconst{wft}\ \isavar{c}{\isacharsemicolon}{\kern0pt}\ \isavar{ent}\ \isavar{{\isasymGamma}}\ {\isacharparenleft}{\kern0pt}\isavar{Dm}\ \isavar{e}{\isacharparenright}{\kern0pt}{\isasymrbrakk}\ {\isasymLongrightarrow}\ \isavar{ent}\ \isavar{{\isasymGamma}}\ {\isacharparenleft}{\kern0pt}\isaconst{fo{\isacharunderscore}{\kern0pt}struct{\isachardot}{\kern0pt}zsx{\isacharunderscore}{\kern0pt}Sat}\ \isavar{Qf}\ \isavar{Ep}\ \isavar{At}\ \isavar{c}\ \isavar{e}\ \isactrlbold B{\isacharparenright}{\kern0pt}}%
}%
\SNIP{Hybrids-Paper-Statements:thm:satx-All-J+1-0}{%
\isakeywordONE{thm}\isamarkupfalse%
\ satx{\isacharunderscore}{\kern0pt}All{\isacharunderscore}{\kern0pt}J%
\isanewline%
}%
\SNIP{Hybrids-Paper-Statements:thm:satx-All-J+1-1}{%
\isa{{\isasymlbrakk}\isaconst{fo{\isacharunderscore}{\kern0pt}struct{\isacharunderscore}{\kern0pt}nind}\ \isavar{W}\ \isavar{HS}\ \isavar{ent}\ \isavar{Dm}\ \isavar{Eq}\ \isavar{Qf}\ \isavar{Ep}\ \isavar{ehC}\ \isavar{etC}\ \isavar{E{\isadigit{0}}{\isachardot}{\kern0pt}{\isadigit{0}}}\ \isavar{Cn}\ \isavar{At}{\isacharsemicolon}{\kern0pt}\ \isaconst{wfcW}\ \isavar{W}\ \isavar{{\isasymGamma}}{\isasymrbrakk}\ {\isasymLongrightarrow}\ \isavar{ent}\ \isavar{{\isasymGamma}}\ {\isacharparenleft}{\kern0pt}\isaconst{fo{\isacharunderscore}{\kern0pt}struct{\isachardot}{\kern0pt}satx{\isacharunderscore}{\kern0pt}axAll}\ \isavar{Qf}\ \isavar{Ep}\ \isavar{At}{\isacharparenright}{\kern0pt}}%
}%
\SNIP{Hybrids-Paper-Statements:thm:satx-All-body+1-0}{%
\isakeywordONE{thm}\isamarkupfalse%
\ satx{\isacharunderscore}{\kern0pt}All{\isacharunderscore}{\kern0pt}body%
\isanewline%
}%
\SNIP{Hybrids-Paper-Statements:thm:satx-All-body+1-1}{%
\isa{{\isasymlbrakk}\isaconst{fo{\isacharunderscore}{\kern0pt}struct{\isacharunderscore}{\kern0pt}nind}\ \isavar{W}\ \isavar{HS}\ \isavar{ent}\ \isavar{Dm}\ \isavar{Eq}\ \isavar{Qf}\ \isavar{Ep}\ \isavar{ehC}\ \isavar{etC}\ \isavar{E{\isadigit{0}}{\isachardot}{\kern0pt}{\isadigit{0}}}\ \isavar{Cn}\ \isavar{At}{\isacharsemicolon}{\kern0pt}\ \isaconst{wfcW}\ \isavar{W}\ \isavar{{\isasymDelta}}{\isacharsemicolon}{\kern0pt}\ \isavar{ent}\ \isavar{{\isasymDelta}}\ {\isacharparenleft}{\kern0pt}\isavar{d}\ \isactrlbold N{\isacharparenright}{\kern0pt}{\isacharsemicolon}{\kern0pt}\ \isaconst{wft}\ \isavar{d}{\isacharsemicolon}{\kern0pt}\ \isavar{ent}\ \isavar{{\isasymDelta}}\ {\isacharparenleft}{\kern0pt}\isavar{Dm}\ \isavar{x}{\isacharparenright}{\kern0pt}{\isasymrbrakk}\ {\isasymLongrightarrow}\ \isavar{ent}\ \isavar{{\isasymDelta}}\ {\isacharparenleft}{\kern0pt}\isaconst{satx{\isacharunderscore}{\kern0pt}iff}\ {\isacharparenleft}{\kern0pt}\isaconst{fo{\isacharunderscore}{\kern0pt}struct{\isachardot}{\kern0pt}zsx{\isacharunderscore}{\kern0pt}Sat}\ \isavar{Qf}\ \isavar{Ep}\ \isavar{At}\ {\isacharparenleft}{\kern0pt}\isaconst{rga{\isachardot}{\kern0pt}zsx{\isacharunderscore}{\kern0pt}mkAll}\ \isavar{d}{\isacharparenright}{\kern0pt}\ \isavar{x}{\isacharparenright}{\kern0pt}\ {\isacharparenleft}{\kern0pt}\isavar{Qf}\ {\isacharparenleft}{\kern0pt}\isactrlbold {\isasymlambda}\isaconst{fo{\isacharunderscore}{\kern0pt}struct{\isachardot}{\kern0pt}zsx{\isacharunderscore}{\kern0pt}Sat}\ \isavar{Qf}\ \isavar{Ep}\ \isavar{At}\ {\isacharparenleft}{\kern0pt}{\isasymupharpoonleft}\isavar{d}{\isacharparenright}{\kern0pt}\ {\isacharparenleft}{\kern0pt}\isavar{Ep}\ \isactrlbold v\isactrlsub {\isadigit{0}}\ {\isacharparenleft}{\kern0pt}{\isasymupharpoonleft}\isavar{x}{\isacharparenright}{\kern0pt}{\isacharparenright}{\kern0pt}{\isacharparenright}{\kern0pt}{\isacharparenright}{\kern0pt}{\isacharparenright}{\kern0pt}}%
}%
\SNIP{Hybrids-Paper-Statements:thm:satx-Neg-J+1-0}{%
\isakeywordONE{thm}\isamarkupfalse%
\ satx{\isacharunderscore}{\kern0pt}Neg{\isacharunderscore}{\kern0pt}J%
\isanewline%
}%
\SNIP{Hybrids-Paper-Statements:thm:satx-Neg-J+1-1}{%
\isa{{\isasymlbrakk}\isaconst{fo{\isacharunderscore}{\kern0pt}struct{\isacharunderscore}{\kern0pt}nind}\ \isavar{W}\ \isavar{HS}\ \isavar{ent}\ \isavar{Dm}\ \isavar{Eq}\ \isavar{Qf}\ \isavar{Ep}\ \isavar{ehC}\ \isavar{etC}\ \isavar{E{\isadigit{0}}{\isachardot}{\kern0pt}{\isadigit{0}}}\ \isavar{Cn}\ \isavar{At}{\isacharsemicolon}{\kern0pt}\ \isaconst{wfcW}\ \isavar{W}\ \isavar{{\isasymGamma}}{\isasymrbrakk}\ {\isasymLongrightarrow}\ \isavar{ent}\ \isavar{{\isasymGamma}}\ {\isacharparenleft}{\kern0pt}\isaconst{fo{\isacharunderscore}{\kern0pt}struct{\isachardot}{\kern0pt}satx{\isacharunderscore}{\kern0pt}axNeg}\ \isavar{Qf}\ \isavar{Ep}\ \isavar{At}{\isacharparenright}{\kern0pt}}%
}%
\SNIP{Hybrids-Paper-Statements:thm:satx-Or-J+1-0}{%
\isakeywordONE{thm}\isamarkupfalse%
\ satx{\isacharunderscore}{\kern0pt}Or{\isacharunderscore}{\kern0pt}J%
\isanewline%
}%
\SNIP{Hybrids-Paper-Statements:thm:satx-Or-J+1-1}{%
\isa{{\isasymlbrakk}\isaconst{fo{\isacharunderscore}{\kern0pt}struct{\isacharunderscore}{\kern0pt}nind}\ \isavar{W}\ \isavar{HS}\ \isavar{ent}\ \isavar{Dm}\ \isavar{Eq}\ \isavar{Qf}\ \isavar{Ep}\ \isavar{ehC}\ \isavar{etC}\ \isavar{E{\isadigit{0}}{\isachardot}{\kern0pt}{\isadigit{0}}}\ \isavar{Cn}\ \isavar{At}{\isacharsemicolon}{\kern0pt}\ \isaconst{wfcW}\ \isavar{W}\ \isavar{{\isasymGamma}}{\isasymrbrakk}\ {\isasymLongrightarrow}\ \isavar{ent}\ \isavar{{\isasymGamma}}\ {\isacharparenleft}{\kern0pt}\isaconst{fo{\isacharunderscore}{\kern0pt}struct{\isachardot}{\kern0pt}satx{\isacharunderscore}{\kern0pt}axOr}\ \isavar{Qf}\ \isavar{Ep}\ \isavar{At}{\isacharparenright}{\kern0pt}}%
}%
\SNIP{Hybrids-Paper-Statements:thm:zsx-Mt-E+1-0}{%
\isakeywordONE{thm}\isamarkupfalse%
\ zsx{\isacharunderscore}{\kern0pt}Mt{\isacharunderscore}{\kern0pt}E%
\isanewline%
}%
\SNIP{Hybrids-Paper-Statements:thm:zsx-Mt-E+1-1}{%
\isa{{\isasymlbrakk}\isaconst{fo{\isacharunderscore}{\kern0pt}struct{\isacharunderscore}{\kern0pt}nind}\ \isavar{W}\ \isavar{HS}\ \isavar{ent}\ \isavar{Dm}\ \isavar{Eq}\ \isavar{Qf}\ \isavar{Ep}\ \isavar{ehC}\ \isavar{etC}\ \isavar{E{\isadigit{0}}{\isachardot}{\kern0pt}{\isadigit{0}}}\ \isavar{Cn}\ \isavar{At}{\isacharsemicolon}{\kern0pt}\ \isavar{ent}\ \isavar{{\isasymGamma}}\ {\isacharparenleft}{\kern0pt}\isaconst{fo{\isacharunderscore}{\kern0pt}struct{\isacharunderscore}{\kern0pt}nind{\isachardot}{\kern0pt}zsx{\isacharunderscore}{\kern0pt}Mt}\ \isavar{Qf}\ \isavar{Ep}\ \isavar{At}\ \isavar{n}{\isacharparenright}{\kern0pt}{\isacharsemicolon}{\kern0pt}\ \isavar{ent}\ \isavar{{\isasymGamma}}\ {\isacharparenleft}{\kern0pt}\isavar{d}\ \isactrlbold N{\isacharparenright}{\kern0pt}{\isacharsemicolon}{\kern0pt}\ \isavar{ent}\ \isavar{{\isasymGamma}}\ {\isacharparenleft}{\kern0pt}\isaconst{rga{\isachardot}{\kern0pt}gapSub}\ \isavar{d}\ \isavar{n}\ \isactrlbold {\isacharequal}{\kern0pt}\ \isactrlbold {\isadigit{0}}{\isacharparenright}{\kern0pt}{\isacharsemicolon}{\kern0pt}\ \isavar{ent}\ \isavar{{\isasymGamma}}\ {\isacharparenleft}{\kern0pt}\isavar{Dm}\ \isavar{e}{\isacharparenright}{\kern0pt}{\isasymrbrakk}\ {\isasymLongrightarrow}\ \isavar{ent}\ \isavar{{\isasymGamma}}\ {\isacharparenleft}{\kern0pt}\isaconst{fo{\isacharunderscore}{\kern0pt}struct{\isachardot}{\kern0pt}zsx{\isacharunderscore}{\kern0pt}Sat}\ \isavar{Qf}\ \isavar{Ep}\ \isavar{At}\ \isavar{d}\ \isavar{e}\ \isactrlbold B{\isacharparenright}{\kern0pt}}%
}%
\SNIP{Hybrids-Paper-Statements:thm:zsx-Mt-I+1-0}{%
\isakeywordONE{thm}\isamarkupfalse%
\ zsx{\isacharunderscore}{\kern0pt}Mt{\isacharunderscore}{\kern0pt}I%
\isanewline%
}%
\SNIP{Hybrids-Paper-Statements:thm:zsx-Mt-I+1-1}{%
\isa{{\isasymlbrakk}\isaconst{fo{\isacharunderscore}{\kern0pt}struct{\isacharunderscore}{\kern0pt}nind}\ \isavar{W}\ \isavar{HS}\ \isavar{ent}\ \isavar{Dm}\ \isavar{Eq}\ \isavar{Qf}\ \isavar{Ep}\ \isavar{ehC}\ \isavar{etC}\ \isavar{E{\isadigit{0}}{\isachardot}{\kern0pt}{\isadigit{0}}}\ \isavar{Cn}\ \isavar{At}{\isacharsemicolon}{\kern0pt}\ \isaconst{wfcW}\ \isavar{W}\ \isavar{{\isasymGamma}}{\isacharsemicolon}{\kern0pt}\ \isavar{ent}\ \isavar{{\isasymGamma}}\ {\isacharparenleft}{\kern0pt}\isavar{n}\ \isactrlbold N{\isacharparenright}{\kern0pt}{\isacharsemicolon}{\kern0pt}\ \isaconst{wft}\ \isavar{n}{\isacharsemicolon}{\kern0pt}\ {\isasymAnd}\isabound{{\isasymDelta}}\ \isabound{j}\ \isabound{e}{\isachardot}{\kern0pt}\ {\isasymlbrakk}\isaconst{wfcW}\ \isavar{W}\ \isabound{{\isasymDelta}}{\isacharsemicolon}{\kern0pt}\ {\isasymAnd}\isabound{{\isasymphi}}{\isachardot}{\kern0pt}\ \isavar{ent}\ \isavar{{\isasymGamma}}\ \isabound{{\isasymphi}}\ {\isasymLongrightarrow}\ \isavar{ent}\ \isabound{{\isasymDelta}}\ \isabound{{\isasymphi}}{\isacharsemicolon}{\kern0pt}\ \isaconst{wft}\ \isabound{j}{\isacharsemicolon}{\kern0pt}\ \isavar{ent}\ \isabound{{\isasymDelta}}\ {\isacharparenleft}{\kern0pt}\isabound{j}\ \isactrlbold N{\isacharparenright}{\kern0pt}{\isacharsemicolon}{\kern0pt}\ \isavar{ent}\ \isabound{{\isasymDelta}}\ {\isacharparenleft}{\kern0pt}\isaconst{rga{\isachardot}{\kern0pt}gapSub}\ \isabound{j}\ \isavar{n}\ \isactrlbold {\isacharequal}{\kern0pt}\ \isactrlbold {\isadigit{0}}{\isacharparenright}{\kern0pt}{\isacharsemicolon}{\kern0pt}\ \isavar{ent}\ \isabound{{\isasymDelta}}\ {\isacharparenleft}{\kern0pt}\isavar{Dm}\ \isabound{e}{\isacharparenright}{\kern0pt}{\isasymrbrakk}\ {\isasymLongrightarrow}\ \isavar{ent}\ \isabound{{\isasymDelta}}\ {\isacharparenleft}{\kern0pt}\isaconst{fo{\isacharunderscore}{\kern0pt}struct{\isachardot}{\kern0pt}zsx{\isacharunderscore}{\kern0pt}Sat}\ \isavar{Qf}\ \isavar{Ep}\ \isavar{At}\ \isabound{j}\ \isabound{e}\ \isactrlbold B{\isacharparenright}{\kern0pt}{\isasymrbrakk}\ {\isasymLongrightarrow}\ \isavar{ent}\ \isavar{{\isasymGamma}}\ {\isacharparenleft}{\kern0pt}\isaconst{fo{\isacharunderscore}{\kern0pt}struct{\isacharunderscore}{\kern0pt}nind{\isachardot}{\kern0pt}zsx{\isacharunderscore}{\kern0pt}Mt}\ \isavar{Qf}\ \isavar{Ep}\ \isavar{At}\ \isavar{n}{\isacharparenright}{\kern0pt}}%
}%
\SNIP{Hybrids-Paper-Statements:thm:zsx-Sat-B-of-cl+1-0}{%
\isakeywordONE{thm}\isamarkupfalse%
\ zsx{\isacharunderscore}{\kern0pt}Sat{\isacharunderscore}{\kern0pt}B{\isacharunderscore}{\kern0pt}of{\isacharunderscore}{\kern0pt}cl%
\isanewline%
}%
\SNIP{Hybrids-Paper-Statements:thm:zsx-Sat-B-of-cl+1-1}{%
\isa{{\isasymlbrakk}\isaconst{fo{\isacharunderscore}{\kern0pt}struct{\isacharunderscore}{\kern0pt}nind}\ \isavar{W}\ \isavar{HS}\ \isavar{ent}\ \isavar{Dm}\ \isavar{Eq}\ \isavar{Qf}\ \isavar{Ep}\ \isavar{ehC}\ \isavar{etC}\ \isavar{E{\isadigit{0}}{\isachardot}{\kern0pt}{\isadigit{0}}}\ \isavar{Cn}\ \isavar{At}{\isacharsemicolon}{\kern0pt}\ \isavar{ent}\ \isavar{{\isasymGamma}}\ {\isacharparenleft}{\kern0pt}\isaconst{fo{\isacharunderscore}{\kern0pt}struct{\isachardot}{\kern0pt}zsx{\isacharunderscore}{\kern0pt}cl}\ \isavar{Qf}\ \isavar{Ep}\ \isavar{At}\ \isavar{c}\ \isavar{e}\ \isactrlbold B{\isacharparenright}{\kern0pt}{\isacharsemicolon}{\kern0pt}\ \isavar{W}\ \isavar{c}{\isacharsemicolon}{\kern0pt}\ \isavar{W}\ \isavar{e}{\isasymrbrakk}\ {\isasymLongrightarrow}\ \isavar{ent}\ \isavar{{\isasymGamma}}\ {\isacharparenleft}{\kern0pt}\isaconst{fo{\isacharunderscore}{\kern0pt}struct{\isachardot}{\kern0pt}zsx{\isacharunderscore}{\kern0pt}Sat}\ \isavar{Qf}\ \isavar{Ep}\ \isavar{At}\ \isavar{c}\ \isavar{e}\ \isactrlbold B{\isacharparenright}{\kern0pt}}%
}%
\SNIP{Hybrids-Paper-Statements:thm:zsx-conv-TB+1-0}{%
\isakeywordONE{thm}\isamarkupfalse%
\ zsx{\isacharunderscore}{\kern0pt}conv{\isacharunderscore}{\kern0pt}TB%
\isanewline%
}%
\SNIP{Hybrids-Paper-Statements:thm:zsx-conv-TB+1-1}{%
\isa{{\isasymlbrakk}\isaconst{fo{\isacharunderscore}{\kern0pt}struct{\isacharunderscore}{\kern0pt}nind}\ \isavar{W}\ \isavar{HS}\ \isavar{ent}\ \isavar{Dm}\ \isavar{Eq}\ \isavar{Qf}\ \isavar{Ep}\ \isavar{ehC}\ \isavar{etC}\ \isavar{E{\isadigit{0}}{\isachardot}{\kern0pt}{\isadigit{0}}}\ \isavar{Cn}\ \isavar{At}{\isacharsemicolon}{\kern0pt}\ \isavar{ent}\ \isavar{{\isasymGamma}}\ {\isacharparenleft}{\kern0pt}\isavar{q}\ \isactrlbold B{\isacharparenright}{\kern0pt}{\isacharsemicolon}{\kern0pt}\ \isavar{HS}\ \isavar{p}\ \isavar{q}{\isacharsemicolon}{\kern0pt}\ \isavar{W}\ \isavar{p}{\isasymrbrakk}\ {\isasymLongrightarrow}\ \isavar{ent}\ \isavar{{\isasymGamma}}\ {\isacharparenleft}{\kern0pt}\isavar{p}\ \isactrlbold B{\isacharparenright}{\kern0pt}}%
}%
\SNIP{Hybrids-Paper-Statements:thm:zsx-lt0W+1-0}{%
\isakeywordONE{thm}\isamarkupfalse%
\ zsx{\isacharunderscore}{\kern0pt}lt{\isadigit{0}}W%
\isanewline%
}%
\SNIP{Hybrids-Paper-Statements:thm:zsx-lt0W+1-1}{%
\isa{{\isasymlbrakk}\isaconst{fo{\isacharunderscore}{\kern0pt}struct{\isacharunderscore}{\kern0pt}nind}\ \isavar{W}\ \isavar{HS}\ \isavar{ent}\ \isavar{Dm}\ \isavar{Eq}\ \isavar{Qf}\ \isavar{Ep}\ \isavar{ehC}\ \isavar{etC}\ \isavar{E{\isadigit{0}}{\isachardot}{\kern0pt}{\isadigit{0}}}\ \isavar{Cn}\ \isavar{At}{\isacharsemicolon}{\kern0pt}\ \isavar{ent}\ \isavar{{\isasymGamma}}\ {\isacharparenleft}{\kern0pt}\isavar{d}\ \isactrlbold N{\isacharparenright}{\kern0pt}{\isacharsemicolon}{\kern0pt}\ \isavar{ent}\ \isavar{{\isasymGamma}}\ {\isacharparenleft}{\kern0pt}\isavar{c}\ \isactrlbold N{\isacharparenright}{\kern0pt}{\isacharsemicolon}{\kern0pt}\ \isavar{ent}\ \isavar{{\isasymGamma}}\ {\isacharparenleft}{\kern0pt}\isaconst{rga{\isachardot}{\kern0pt}gapSub}\ {\isacharparenleft}{\kern0pt}\isactrlbold S\ \isavar{d}{\isacharparenright}{\kern0pt}\ \isavar{c}\ \isactrlbold {\isacharequal}{\kern0pt}\ \isactrlbold {\isadigit{0}}{\isacharparenright}{\kern0pt}{\isacharsemicolon}{\kern0pt}\ \isavar{ent}\ \isavar{{\isasymGamma}}\ {\isacharparenleft}{\kern0pt}\isaconst{rga{\isachardot}{\kern0pt}gapSub}\ \isavar{c}\ \isactrlbold {\isadigit{0}}\ \isactrlbold {\isacharequal}{\kern0pt}\ \isactrlbold {\isadigit{0}}{\isacharparenright}{\kern0pt}{\isacharsemicolon}{\kern0pt}\ \isaconst{wft}\ \isavar{d}{\isacharsemicolon}{\kern0pt}\ \isaconst{wft}\ \isavar{c}{\isasymrbrakk}\ {\isasymLongrightarrow}\ \isavar{ent}\ \isavar{{\isasymGamma}}\ {\isacharparenleft}{\kern0pt}\isactrlbold {\isasymnot}\isaconst{rga{\isachardot}{\kern0pt}gapSub}\ {\isacharparenleft}{\kern0pt}\isactrlbold S\ \isavar{d}{\isacharparenright}{\kern0pt}\ \isactrlbold {\isadigit{0}}\ \isactrlbold {\isacharequal}{\kern0pt}\ \isactrlbold {\isadigit{0}}{\isacharparenright}{\kern0pt}\isasep\isanewline%
}%
\SNIP{Hybrids-Paper-Statements:thm:zsx-lt0W+1-2}{%
{\isasymlbrakk}\isaconst{fo{\isacharunderscore}{\kern0pt}struct{\isacharunderscore}{\kern0pt}nind}\ \isavar{W}\ \isavar{HS}\ \isavar{ent}\ \isavar{Dm}\ \isavar{Eq}\ \isavar{Qf}\ \isavar{Ep}\ \isavar{ehC}\ \isavar{etC}\ \isavar{E{\isadigit{0}}{\isachardot}{\kern0pt}{\isadigit{0}}}\ \isavar{Cn}\ \isavar{At}{\isacharsemicolon}{\kern0pt}\ \isavar{ent}\ \isavar{{\isasymGamma}}\ {\isacharparenleft}{\kern0pt}\isavar{d}\ \isactrlbold N{\isacharparenright}{\kern0pt}{\isacharsemicolon}{\kern0pt}\ \isavar{ent}\ \isavar{{\isasymGamma}}\ {\isacharparenleft}{\kern0pt}\isavar{c}\ \isactrlbold N{\isacharparenright}{\kern0pt}{\isacharsemicolon}{\kern0pt}\ \isavar{ent}\ \isavar{{\isasymGamma}}\ {\isacharparenleft}{\kern0pt}\isaconst{rga{\isachardot}{\kern0pt}gapSub}\ {\isacharparenleft}{\kern0pt}\isactrlbold S\ \isavar{d}{\isacharparenright}{\kern0pt}\ \isavar{c}\ \isactrlbold {\isacharequal}{\kern0pt}\ \isactrlbold {\isadigit{0}}{\isacharparenright}{\kern0pt}{\isacharsemicolon}{\kern0pt}\ \isavar{ent}\ \isavar{{\isasymGamma}}\ {\isacharparenleft}{\kern0pt}\isaconst{rga{\isachardot}{\kern0pt}gapSub}\ \isavar{c}\ \isactrlbold {\isadigit{0}}\ \isactrlbold {\isacharequal}{\kern0pt}\ \isactrlbold {\isadigit{0}}{\isacharparenright}{\kern0pt}{\isacharsemicolon}{\kern0pt}\ \isaconst{wft}\ \isavar{d}{\isacharsemicolon}{\kern0pt}\ \isaconst{wft}\ \isavar{c}{\isasymrbrakk}\ {\isasymLongrightarrow}\ \isavar{ent}\ \isavar{{\isasymGamma}}\ {\isacharparenleft}{\kern0pt}\isaconst{rga{\isachardot}{\kern0pt}gapSub}\ {\isacharparenleft}{\kern0pt}\isactrlbold S\ \isavar{d}{\isacharparenright}{\kern0pt}\ \isactrlbold {\isadigit{0}}\ \isactrlbold {\isacharequal}{\kern0pt}\ \isactrlbold {\isadigit{0}}{\isacharparenright}{\kern0pt}}%
}%
\SNIP{Hybrids-Paper-Statements:thm:zsx-lt-predW+1-0}{%
\isakeywordONE{thm}\isamarkupfalse%
\ zsx{\isacharunderscore}{\kern0pt}lt{\isacharunderscore}{\kern0pt}predW%
\isanewline%
}%
\SNIP{Hybrids-Paper-Statements:thm:zsx-lt-predW+1-1}{%
\isa{{\isasymlbrakk}\isaconst{fo{\isacharunderscore}{\kern0pt}struct{\isacharunderscore}{\kern0pt}nind}\ \isavar{W}\ \isavar{HS}\ \isavar{ent}\ \isavar{Dm}\ \isavar{Eq}\ \isavar{Qf}\ \isavar{Ep}\ \isavar{ehC}\ \isavar{etC}\ \isavar{E{\isadigit{0}}{\isachardot}{\kern0pt}{\isadigit{0}}}\ \isavar{Cn}\ \isavar{At}{\isacharsemicolon}{\kern0pt}\ \isavar{ent}\ \isavar{{\isasymGamma}}\ {\isacharparenleft}{\kern0pt}\isavar{d}\ \isactrlbold N{\isacharparenright}{\kern0pt}{\isacharsemicolon}{\kern0pt}\ \isavar{ent}\ \isavar{{\isasymGamma}}\ {\isacharparenleft}{\kern0pt}\isavar{c}\ \isactrlbold N{\isacharparenright}{\kern0pt}{\isacharsemicolon}{\kern0pt}\ \isavar{ent}\ \isavar{{\isasymGamma}}\ {\isacharparenleft}{\kern0pt}\isavar{n}\ \isactrlbold N{\isacharparenright}{\kern0pt}{\isacharsemicolon}{\kern0pt}\ \isavar{ent}\ \isavar{{\isasymGamma}}\ {\isacharparenleft}{\kern0pt}\isaconst{rga{\isachardot}{\kern0pt}gapSub}\ {\isacharparenleft}{\kern0pt}\isactrlbold S\ \isavar{d}{\isacharparenright}{\kern0pt}\ \isavar{c}\ \isactrlbold {\isacharequal}{\kern0pt}\ \isactrlbold {\isadigit{0}}{\isacharparenright}{\kern0pt}{\isacharsemicolon}{\kern0pt}\ \isavar{ent}\ \isavar{{\isasymGamma}}\ {\isacharparenleft}{\kern0pt}\isaconst{rga{\isachardot}{\kern0pt}gapSub}\ \isavar{c}\ {\isacharparenleft}{\kern0pt}\isactrlbold S\ \isavar{n}{\isacharparenright}{\kern0pt}\ \isactrlbold {\isacharequal}{\kern0pt}\ \isactrlbold {\isadigit{0}}{\isacharparenright}{\kern0pt}{\isacharsemicolon}{\kern0pt}\ \isaconst{wft}\ \isavar{d}{\isacharsemicolon}{\kern0pt}\ \isaconst{wft}\ \isavar{c}{\isacharsemicolon}{\kern0pt}\ \isaconst{wft}\ \isavar{n}{\isasymrbrakk}\ {\isasymLongrightarrow}\ \isavar{ent}\ \isavar{{\isasymGamma}}\ {\isacharparenleft}{\kern0pt}\isaconst{rga{\isachardot}{\kern0pt}gapSub}\ \isavar{d}\ \isavar{n}\ \isactrlbold {\isacharequal}{\kern0pt}\ \isactrlbold {\isadigit{0}}{\isacharparenright}{\kern0pt}}%
}%
\SNIP{Hybrids-Paper-Statements:thm:zsx-tot-step+1-0}{%
\isakeywordONE{thm}\isamarkupfalse%
\ zsx{\isacharunderscore}{\kern0pt}tot{\isacharunderscore}{\kern0pt}step%
\isanewline%
}%
\SNIP{Hybrids-Paper-Statements:thm:zsx-tot-step+1-1}{%
\isa{{\isasymlbrakk}\isaconst{fo{\isacharunderscore}{\kern0pt}struct{\isacharunderscore}{\kern0pt}nind}\ \isavar{W}\ \isavar{HS}\ \isavar{ent}\ \isavar{Dm}\ \isavar{Eq}\ \isavar{Qf}\ \isavar{Ep}\ \isavar{ehC}\ \isavar{etC}\ \isavar{E{\isadigit{0}}{\isachardot}{\kern0pt}{\isadigit{0}}}\ \isavar{Cn}\ \isavar{At}{\isacharsemicolon}{\kern0pt}\ \isaconst{wfcW}\ \isavar{W}\ \isavar{{\isasymGamma}}{\isacharsemicolon}{\kern0pt}\ \isavar{ent}\ \isavar{{\isasymGamma}}\ {\isacharparenleft}{\kern0pt}\isavar{c}\ \isactrlbold N{\isacharparenright}{\kern0pt}{\isacharsemicolon}{\kern0pt}\ \isaconst{wft}\ \isavar{c}{\isacharsemicolon}{\kern0pt}\ \isavar{ent}\ \isavar{{\isasymGamma}}\ {\isacharparenleft}{\kern0pt}\isavar{Dm}\ \isavar{e}{\isacharparenright}{\kern0pt}{\isacharsemicolon}{\kern0pt}\ {\isasymAnd}\isabound{{\isasymDelta}}\ \isabound{d}\ \isabound{e{\isacharprime}{\kern0pt}}{\isachardot}{\kern0pt}\ {\isasymlbrakk}\isaconst{wfcW}\ \isavar{W}\ \isabound{{\isasymDelta}}{\isacharsemicolon}{\kern0pt}\ {\isasymAnd}\isabound{{\isasymphi}}{\isachardot}{\kern0pt}\ \isavar{ent}\ \isavar{{\isasymGamma}}\ \isabound{{\isasymphi}}\ {\isasymLongrightarrow}\ \isavar{ent}\ \isabound{{\isasymDelta}}\ \isabound{{\isasymphi}}{\isacharsemicolon}{\kern0pt}\ \isaconst{wft}\ \isabound{d}{\isacharsemicolon}{\kern0pt}\ \isavar{ent}\ \isabound{{\isasymDelta}}\ {\isacharparenleft}{\kern0pt}\isabound{d}\ \isactrlbold N{\isacharparenright}{\kern0pt}{\isacharsemicolon}{\kern0pt}\ \isavar{ent}\ \isabound{{\isasymDelta}}\ {\isacharparenleft}{\kern0pt}\isaconst{rga{\isachardot}{\kern0pt}gapSub}\ {\isacharparenleft}{\kern0pt}\isactrlbold S\ \isabound{d}{\isacharparenright}{\kern0pt}\ \isavar{c}\ \isactrlbold {\isacharequal}{\kern0pt}\ \isactrlbold {\isadigit{0}}{\isacharparenright}{\kern0pt}{\isacharsemicolon}{\kern0pt}\ \isavar{ent}\ \isabound{{\isasymDelta}}\ {\isacharparenleft}{\kern0pt}\isavar{Dm}\ \isabound{e{\isacharprime}{\kern0pt}}{\isacharparenright}{\kern0pt}{\isasymrbrakk}\ {\isasymLongrightarrow}\ \isavar{ent}\ \isabound{{\isasymDelta}}\ {\isacharparenleft}{\kern0pt}\isaconst{fo{\isacharunderscore}{\kern0pt}struct{\isachardot}{\kern0pt}zsx{\isacharunderscore}{\kern0pt}Sat}\ \isavar{Qf}\ \isavar{Ep}\ \isavar{At}\ \isabound{d}\ \isabound{e{\isacharprime}{\kern0pt}}\ \isactrlbold B{\isacharparenright}{\kern0pt}{\isasymrbrakk}\ {\isasymLongrightarrow}\ \isavar{ent}\ \isavar{{\isasymGamma}}\ {\isacharparenleft}{\kern0pt}\isaconst{fo{\isacharunderscore}{\kern0pt}struct{\isachardot}{\kern0pt}zsx{\isacharunderscore}{\kern0pt}Sat}\ \isavar{Qf}\ \isavar{Ep}\ \isavar{At}\ \isavar{c}\ \isavar{e}\ \isactrlbold B{\isacharparenright}{\kern0pt}}%
}%
\SNIP{Hybrids-Paper-Statements:context:wellorder+3-0}{%
\isakeywordONE{context}\isamarkupfalse%
\ wellorder%
}%
\SNIP{Hybrids-Paper-Statements:thm:LeastI+1-0}{%
\isakeywordONE{thm}\isamarkupfalse%
\ LeastI%
\isanewline%
}%
\SNIP{Hybrids-Paper-Statements:thm:LeastI+1-1}{%
\isa{{\isasymlbrakk}\isaconst{class{\isachardot}{\kern0pt}wellorder}\ \isavar{less{\isacharunderscore}{\kern0pt}eq}\ \isavar{less}{\isacharsemicolon}{\kern0pt}\ \isavar{P}\ \isavar{k}{\isasymrbrakk}\ {\isasymLongrightarrow}\ \isavar{P}\ {\isacharparenleft}{\kern0pt}\isaconst{ord{\isachardot}{\kern0pt}Least}\ \isavar{less{\isacharunderscore}{\kern0pt}eq}\ \isavar{P}{\isacharparenright}{\kern0pt}}%
}%
\SNIP{Hybrids-Paper-Statements:context:sig-model+1-0}{%
\isakeywordONE{context}\isamarkupfalse%
\ sig{\isacharunderscore}{\kern0pt}model%
}%
\SNIP{Hybrids-Paper-Statements:thm:M-upd+1-0}{%
\isakeywordONE{thm}\isamarkupfalse%
\ M{\isacharunderscore}{\kern0pt}upd%
\isanewline%
}%
\SNIP{Hybrids-Paper-Statements:thm:M-upd+1-1}{%
\isa{{\isasymlbrakk}\isaconst{sig{\isacharunderscore}{\kern0pt}model}\ \isavar{W}\ \isavar{HS}\ \isavar{M}{\isacharsemicolon}{\kern0pt}\ \isavar{M}\ \isavar{e}\ \isavar{u}\ \isavar{n}{\isacharsemicolon}{\kern0pt}\ \isavar{M}\ \isavar{e}\ \isavar{u{\isacharprime}{\kern0pt}}\ \isavar{n}{\isacharsemicolon}{\kern0pt}\ \isavar{M}\ \isavar{e}\ {\isacharparenleft}{\kern0pt}\isavar{{\isasymsigma}}{\isacharparenleft}{\kern0pt}\isavar{i}\ {\isacharcolon}{\kern0pt}{\isacharequal}{\kern0pt}\ \isavar{u}{\isacharparenright}{\kern0pt}\ {\isasymdownharpoonleft}\ \isavar{p}{\isacharparenright}{\kern0pt}\ \isavar{r}{\isasymrbrakk}\ {\isasymLongrightarrow}\ \isavar{M}\ \isavar{e}\ {\isacharparenleft}{\kern0pt}\isavar{{\isasymsigma}}{\isacharparenleft}{\kern0pt}\isavar{i}\ {\isacharcolon}{\kern0pt}{\isacharequal}{\kern0pt}\ \isavar{u{\isacharprime}{\kern0pt}}{\isacharparenright}{\kern0pt}\ {\isasymdownharpoonleft}\ \isavar{p}{\isacharparenright}{\kern0pt}\ \isavar{r}}%
}%
\SNIP{Hybrids-Paper-Statements:thm:sm-nat-ind-any+1-0}{%
\isakeywordONE{thm}\isamarkupfalse%
\ sm{\isacharunderscore}{\kern0pt}nat{\isacharunderscore}{\kern0pt}ind{\isacharunderscore}{\kern0pt}any%
\isanewline%
}%
\SNIP{Hybrids-Paper-Statements:thm:sm-nat-ind-any+1-1}{%
\isa{{\isasymlbrakk}\isaconst{sig{\isacharunderscore}{\kern0pt}model}\ \isavar{W}\ \isavar{HS}\ \isavar{M}{\isacharsemicolon}{\kern0pt}\ \isaconst{smjtW}\ \isavar{W}\ \isavar{M}\ \isavar{{\isasymGamma}}\ {\isacharparenleft}{\kern0pt}{\isacharbrackleft}{\kern0pt}\isavar{i}{\isasymZpinj}\isactrlbold {\isadigit{0}}{\isacharbrackright}{\kern0pt}\isavar{c}{\isacharparenright}{\kern0pt}{\isacharsemicolon}{\kern0pt}\ \isaconst{smjtW}\ \isavar{W}\ \isavar{M}\ {\isacharparenleft}{\kern0pt}\isaconst{trmVar}\ \isavar{i}\ \isactrlbold N\ {\isasymtriangleright}\ \isavar{c}\ {\isasymtriangleright}\ \isavar{{\isasymGamma}}{\isacharparenright}{\kern0pt}\ {\isacharparenleft}{\kern0pt}{\isacharbrackleft}{\kern0pt}\isavar{i}{\isasymZpinj}\isactrlbold S\ \isaconst{trmVar}\ \isavar{i}{\isacharbrackright}{\kern0pt}\isavar{c}{\isacharparenright}{\kern0pt}{\isacharsemicolon}{\kern0pt}\ \isaconst{smjtW}\ \isavar{W}\ \isavar{M}\ \isavar{{\isasymGamma}}\ {\isacharparenleft}{\kern0pt}\isavar{a}\ \isactrlbold N{\isacharparenright}{\kern0pt}{\isacharsemicolon}{\kern0pt}\ {\isasymnot}\ \isaconst{free}\ \isavar{i}\ \isavar{{\isasymGamma}}{\isasymrbrakk}\ {\isasymLongrightarrow}\ \isaconst{smjtW}\ \isavar{W}\ \isavar{M}\ \isavar{{\isasymGamma}}\ {\isacharparenleft}{\kern0pt}{\isacharbrackleft}{\kern0pt}\isavar{i}{\isasymZpinj}\isavar{a}{\isacharbrackright}{\kern0pt}\isavar{c}{\isacharparenright}{\kern0pt}}%
}%
\SNIP{Hybrids-Paper-Statements:context:gsem-sound+3-0}{%
\isakeywordONE{context}\isamarkupfalse%
\ gsem{\isacharunderscore}{\kern0pt}sound%
}%
\SNIP{Hybrids-Paper-Statements:thm:S-split+1-0}{%
\isakeywordONE{thm}\isamarkupfalse%
\ S{\isacharunderscore}{\kern0pt}split%
\isanewline%
}%
\SNIP{Hybrids-Paper-Statements:thm:S-split+1-1}{%
\isa{{\isasymlbrakk}\isaconst{gsem{\isacharunderscore}{\kern0pt}sound}\ \isavar{S}\ \isavar{X}{\isacharsemicolon}{\kern0pt}\ \isavar{S}\ \isavar{P}\ \isavar{H}\ \isavar{c}{\isasymrbrakk}\ {\isasymLongrightarrow}\ \isavar{P}\ {\isasymD}{\isasymlbrakk}\isavar{H}\ {\isasymturnstile}\ \isavar{c}{\isasymrbrakk}\ {\isasymor}\ \isavar{X}\ \isavar{P}\ \isavar{H}\ \isavar{c}}%
}%
\SNIP{Hybrids-Paper-Statements:thm:gs-disj-prop+1-0}{%
\isakeywordONE{thm}\isamarkupfalse%
\ gs{\isacharunderscore}{\kern0pt}disj{\isacharunderscore}{\kern0pt}prop%
\isanewline%
}%
\SNIP{Hybrids-Paper-Statements:thm:gs-disj-prop+1-1}{%
\isa{{\isasymlbrakk}\isaconst{gsem{\isacharunderscore}{\kern0pt}sound}\ \isavar{S}\ \isavar{X}{\isacharsemicolon}{\kern0pt}\ \isaconst{prf{\isacharunderscore}{\kern0pt}derives{\isachardot}{\kern0pt}entails}\ \isavar{S}\ {\isasymemptyset}\ {\isacharparenleft}{\kern0pt}\isavar{a}\ \isactrlbold {\isasymor}\ \isavar{b}{\isacharparenright}{\kern0pt}{\isasymrbrakk}\ {\isasymLongrightarrow}\ \isaconst{prf{\isacharunderscore}{\kern0pt}derives{\isachardot}{\kern0pt}entails}\ \isavar{S}\ {\isasymemptyset}\ \isavar{a}\ {\isasymor}\ \isaconst{prf{\isacharunderscore}{\kern0pt}derives{\isachardot}{\kern0pt}entails}\ \isavar{S}\ {\isasymemptyset}\ \isavar{b}}%
}%
\SNIP{Hybrids-Paper-Statements:thm:gs-not-all-witness+1-0}{%
\isakeywordONE{thm}\isamarkupfalse%
\ gs{\isacharunderscore}{\kern0pt}not{\isacharunderscore}{\kern0pt}all{\isacharunderscore}{\kern0pt}witness%
\isanewline%
}%
\SNIP{Hybrids-Paper-Statements:thm:gs-not-all-witness+1-1}{%
\isa{{\isasymlbrakk}\isaconst{gsem{\isacharunderscore}{\kern0pt}sound}\ \isavar{S}\ \isavar{X}{\isacharsemicolon}{\kern0pt}\ \isaconst{prf{\isacharunderscore}{\kern0pt}derives{\isachardot}{\kern0pt}entails}\ \isavar{S}\ {\isasymemptyset}\ {\isacharparenleft}{\kern0pt}\isactrlbold {\isasymnot}\isactrlbold A\ \isactrlbold {\isasymcdot}\ \isavar{u}{\isacharparenright}{\kern0pt}{\isasymrbrakk}\ {\isasymLongrightarrow}\ {\isasymexists}\isabound{n}{\isachardot}{\kern0pt}\ \isaconst{prf{\isacharunderscore}{\kern0pt}derives{\isachardot}{\kern0pt}entails}\ \isavar{S}\ {\isasymemptyset}\ {\isacharparenleft}{\kern0pt}\isactrlbold {\isasymnot}\isavar{u}\ \isactrlbold {\isasymcdot}\ {\isacharparenleft}{\kern0pt}\isactrlbold n\isabound{n}{\isacharparenright}{\kern0pt}{\isacharparenright}{\kern0pt}}%
}%
\SNIP{Hybrids-Paper-Statements:thm:gs-open-iff+1-0}{%
\isakeywordONE{thm}\isamarkupfalse%
\ gs{\isacharunderscore}{\kern0pt}open{\isacharunderscore}{\kern0pt}iff%
\isanewline%
}%
\SNIP{Hybrids-Paper-Statements:thm:gs-open-iff+1-1}{%
\isa{{\isasymlbrakk}\isaconst{gsem{\isacharunderscore}{\kern0pt}sound}\ \isavar{S}\ \isavar{X}{\isacharsemicolon}{\kern0pt}\ \isaconst{wft}\ \isavar{c}{\isasymrbrakk}\ {\isasymLongrightarrow}\ \isaconst{prf{\isacharunderscore}{\kern0pt}derives{\isachardot}{\kern0pt}entails}\ \isavar{S}\ {\isasymemptyset}\ \isavar{c}\ {\isacharequal}{\kern0pt}\ {\isacharparenleft}{\kern0pt}{\isasymexists}\isabound{s}{\isachardot}{\kern0pt}\ \isaconst{gsem{\isachardot}{\kern0pt}gwosr}\ \isavar{S}\ \isabound{s}\ \isavar{c}\ {\isasymlbrace}\isaconst{True}{\isasymrbrace}{\isacharparenright}{\kern0pt}}%
}%
\SNIP{Hybrids-Paper-Statements:thm:gs-provable-gwosr+1-0}{%
\isakeywordONE{thm}\isamarkupfalse%
\ gs{\isacharunderscore}{\kern0pt}provable{\isacharunderscore}{\kern0pt}gwosr%
\isanewline%
}%
\SNIP{Hybrids-Paper-Statements:thm:gs-provable-gwosr+1-1}{%
\isa{{\isasymlbrakk}\isaconst{gsem{\isacharunderscore}{\kern0pt}sound}\ \isavar{S}\ \isavar{X}{\isacharsemicolon}{\kern0pt}\ \isaconst{prf{\isacharunderscore}{\kern0pt}derives{\isachardot}{\kern0pt}entails}\ \isavar{S}\ {\isasymemptyset}\ \isavar{c}{\isasymrbrakk}\ {\isasymLongrightarrow}\ {\isasymexists}\isabound{s}{\isachardot}{\kern0pt}\ \isaconst{gsem{\isachardot}{\kern0pt}gwosr}\ \isavar{S}\ \isabound{s}\ \isavar{c}\ {\isasymlbrace}\isaconst{True}{\isasymrbrace}}%
}%
\SNIP{Hybrids-Paper-Statements:thm:pg-cert-not-gap-step+1-0}{%
\isakeywordONE{thm}\isamarkupfalse%
\ pg{\isacharunderscore}{\kern0pt}cert{\isacharunderscore}{\kern0pt}not{\isacharunderscore}{\kern0pt}gap{\isacharunderscore}{\kern0pt}step%
\isanewline%
}%
\SNIP{Hybrids-Paper-Statements:thm:pg-cert-not-gap-step+1-1}{%
\isa{{\isasymlbrakk}\isaconst{gsem{\isacharunderscore}{\kern0pt}sound}\ \isavar{S}\ \isavar{X}{\isacharsemicolon}{\kern0pt}\ \isaconst{hstep}\ {\isacharparenleft}{\kern0pt}\isavar{f}\ \isactrlbold {\isasymcdot}\ {\isacharparenleft}{\kern0pt}\isactrlbold n\isavar{n}{\isacharparenright}{\kern0pt}{\isacharparenright}{\kern0pt}\ \isavar{{\isasymphi}}{\isacharsemicolon}{\kern0pt}\ \isaconst{wft}\ \isavar{f}{\isacharsemicolon}{\kern0pt}\ {\isasymnot}\ \isaconst{kst{\isacharunderscore}{\kern0pt}decided}\ {\isacharparenleft}{\kern0pt}\isaconst{prf{\isacharunderscore}{\kern0pt}derives{\isachardot}{\kern0pt}entails}\ \isavar{S}{\isacharparenright}{\kern0pt}\ \isavar{{\isasymphi}}{\isasymrbrakk}\ {\isasymLongrightarrow}\ {\isasymnot}\ \isaconst{pg{\isacharunderscore}{\kern0pt}cert}\ {\isacharparenleft}{\kern0pt}\isaconst{prf{\isacharunderscore}{\kern0pt}derives{\isachardot}{\kern0pt}entails}\ \isavar{S}{\isacharparenright}{\kern0pt}\ \isavar{f}}%
}%
\SNIP{Hybrids-Paper-Statements:thm:pg-no-fict+1-0}{%
\isakeywordONE{thm}\isamarkupfalse%
\ pg{\isacharunderscore}{\kern0pt}no{\isacharunderscore}{\kern0pt}fict%
\isanewline%
}%
\SNIP{Hybrids-Paper-Statements:thm:pg-no-fict+1-1}{%
\isa{\isaconst{gsem{\isacharunderscore}{\kern0pt}sound}\ \isavar{S}\ \isavar{X}\ {\isasymLongrightarrow}\ {\isasymnot}\ \isaconst{kst{\isacharunderscore}{\kern0pt}fict}\ {\isacharparenleft}{\kern0pt}\isaconst{prf{\isacharunderscore}{\kern0pt}derives{\isachardot}{\kern0pt}entails}\ \isavar{S}{\isacharparenright}{\kern0pt}\ \isavar{{\isasymphi}}}%
}%
\SNIP{Hybrids-Paper-Statements:thm:pgf2-hcMem-not-cert+1-0}{%
\isakeywordONE{thm}\isamarkupfalse%
\ pgf{\isadigit{2}}{\isacharunderscore}{\kern0pt}hcMem{\isacharunderscore}{\kern0pt}not{\isacharunderscore}{\kern0pt}cert%
\isanewline%
}%
\SNIP{Hybrids-Paper-Statements:thm:pgf2-hcMem-not-cert+1-1}{%
\isa{{\isasymlbrakk}\isaconst{gsem{\isacharunderscore}{\kern0pt}sound}\ \isavar{S}\ \isavar{X}{\isacharsemicolon}{\kern0pt}\ {\isasymnot}\ \isaconst{prf{\isacharunderscore}{\kern0pt}derives{\isachardot}{\kern0pt}entails}\ \isavar{S}\ {\isasymemptyset}\ {\isacharparenleft}{\kern0pt}\isactrlbold A\ \isactrlbold {\isasymcdot}\ \isaconst{ofam}\ \isavar{x}\ \isactrlbold B{\isacharparenright}{\kern0pt}{\isasymrbrakk}\ {\isasymLongrightarrow}\ {\isasymnot}\ \isaconst{pg{\isacharunderscore}{\kern0pt}cert}\ {\isacharparenleft}{\kern0pt}\isaconst{prf{\isacharunderscore}{\kern0pt}derives{\isachardot}{\kern0pt}entails}\ \isavar{S}{\isacharparenright}{\kern0pt}\ \isaconst{pgfFam{\isadigit{2}}}}%
}%
\SNIP{Hybrids-Paper-Statements:thm:prf-gowsjt+1-0}{%
\isakeywordONE{thm}\isamarkupfalse%
\ prf{\isacharunderscore}{\kern0pt}gowsjt%
\isanewline%
}%
\SNIP{Hybrids-Paper-Statements:thm:prf-gowsjt+1-1}{%
\isa{{\isasymlbrakk}\isaconst{gsem{\isacharunderscore}{\kern0pt}sound}\ \isavar{S}\ \isavar{X}{\isacharsemicolon}{\kern0pt}\ \isaconst{prf{\isacharunderscore}{\kern0pt}derives{\isachardot}{\kern0pt}valid}\ \isavar{S}\ \isavar{P}{\isacharsemicolon}{\kern0pt}\ \isavar{P}\ {\isasymC}{\isasymlbrakk}\isavar{H}\ {\isasymturnstile}\ \isavar{c}{\isasymrbrakk}{\isacharsemicolon}{\kern0pt}\ \isaconst{wfc}\ \isavar{H}{\isasymrbrakk}\ {\isasymLongrightarrow}\ \isaconst{gsem{\isachardot}{\kern0pt}gowsjt}\ \isavar{S}\ \isavar{H}\ \isavar{c}}%
}%
\SNIP{Hybrids-Paper-Statements:thm:X-sound+2-0}{%
\isakeywordONE{thm}\isamarkupfalse%
\ X{\isacharunderscore}{\kern0pt}sound%
\isanewline%
}%
\SNIP{Hybrids-Paper-Statements:thm:X-sound+2-1}{%
\isa{{\isasymlbrakk}\isaconst{gsem{\isacharunderscore}{\kern0pt}sound}\ \isavar{S}\ \isavar{X}{\isacharsemicolon}{\kern0pt}\ \isavar{X}\ \isavar{P}\ \isavar{H}\ \isavar{c}{\isacharsemicolon}{\kern0pt}\ \isaconst{prf{\isacharunderscore}{\kern0pt}derives{\isachardot}{\kern0pt}valid}\ \isavar{S}\ \isavar{P}{\isacharsemicolon}{\kern0pt}\ {\isasymAnd}\isabound{H{\isacharprime}{\kern0pt}}\ \isabound{c{\isacharprime}{\kern0pt}}{\isachardot}{\kern0pt}\ {\isasymlbrakk}\isavar{P}\ {\isasymC}{\isasymlbrakk}\isabound{H{\isacharprime}{\kern0pt}}\ {\isasymturnstile}\ \isabound{c{\isacharprime}{\kern0pt}}{\isasymrbrakk}{\isacharsemicolon}{\kern0pt}\ \isaconst{wfc}\ \isabound{H{\isacharprime}{\kern0pt}}{\isasymrbrakk}\ {\isasymLongrightarrow}\ \isaconst{gsem{\isachardot}{\kern0pt}gowsjt}\ \isavar{S}\ \isabound{H{\isacharprime}{\kern0pt}}\ \isabound{c{\isacharprime}{\kern0pt}}{\isacharsemicolon}{\kern0pt}\ \isaconst{wfc}\ \isavar{H}{\isasymrbrakk}\ {\isasymLongrightarrow}\ \isaconst{gsem{\isachardot}{\kern0pt}gowsjt}\ \isavar{S}\ \isavar{H}\ \isavar{c}}%
}%
\SNIP{Hybrids-Paper-Statements:context:gset-sigW+1-0}{%
\isakeywordONE{context}\isamarkupfalse%
\ gset{\isacharunderscore}{\kern0pt}sigW%
}%
\SNIP{Hybrids-Paper-Statements:thm:W-gz-tr+1-0}{%
\isakeywordONE{thm}\isamarkupfalse%
\ W{\isacharunderscore}{\kern0pt}gz{\isacharunderscore}{\kern0pt}tr%
\isanewline%
}%
\SNIP{Hybrids-Paper-Statements:thm:W-gz-tr+1-1}{%
\isa{\isaconst{gset{\isacharunderscore}{\kern0pt}sigW}\ \isavar{sS}\ \isavar{sEq}\ \isavar{sMem}\ \isavar{sAll}\ \isavar{W}\ \isavar{HS}\ {\isasymLongrightarrow}\ \isavar{W}\ {\isacharparenleft}{\kern0pt}\isaconst{gset{\isacharunderscore}{\kern0pt}ops{\isachardot}{\kern0pt}gz{\isacharunderscore}{\kern0pt}tr}\ \isavar{sEq}\ \isavar{sMem}\ \isavar{sAll}\ \isavar{{\isasymphi}}{\isacharparenright}{\kern0pt}}%
}%
\SNIP{Hybrids-Paper-Statements:thm:free-gz-tr+1-0}{%
\isakeywordONE{thm}\isamarkupfalse%
\ free{\isacharunderscore}{\kern0pt}gz{\isacharunderscore}{\kern0pt}tr%
\isanewline%
}%
\SNIP{Hybrids-Paper-Statements:thm:free-gz-tr+1-1}{%
\isa{{\isasymlbrakk}\isaconst{gset{\isacharunderscore}{\kern0pt}sigW}\ \isavar{sS}\ \isavar{sEq}\ \isavar{sMem}\ \isavar{sAll}\ \isavar{W}\ \isavar{HS}{\isacharsemicolon}{\kern0pt}\ \isaconst{free}\ \isavar{i}\ {\isacharparenleft}{\kern0pt}\isaconst{gset{\isacharunderscore}{\kern0pt}ops{\isachardot}{\kern0pt}gz{\isacharunderscore}{\kern0pt}tr}\ \isavar{sEq}\ \isavar{sMem}\ \isavar{sAll}\ \isavar{{\isasymphi}}{\isacharparenright}{\kern0pt}{\isasymrbrakk}\ {\isasymLongrightarrow}\ \isaconst{free}\ \isavar{i}\ \isavar{{\isasymphi}}}%
}%
\SNIP{Hybrids-Paper-Statements:thm:gzTh-lift0+1-0}{%
\isakeywordONE{thm}\isamarkupfalse%
\ gzTh{\isacharunderscore}{\kern0pt}lift{\isadigit{0}}%
\isanewline%
}%
\SNIP{Hybrids-Paper-Statements:thm:gzTh-lift0+1-1}{%
\isa{\isaconst{gset{\isacharunderscore}{\kern0pt}sigW}\ \isavar{sS}\ \isavar{sEq}\ \isavar{sMem}\ \isavar{sAll}\ \isavar{W}\ \isavar{HS}\ {\isasymLongrightarrow}\ \isaconst{gset{\isacharunderscore}{\kern0pt}sigW{\isachardot}{\kern0pt}gzTh}\ \isavar{sS}\ {\isacharparenleft}{\kern0pt}{\isadigit{0}}\ {\isasymtriangleright}\ \isaconst{Suc}\ {\isacharbar}{\kern0pt}{\isacharbackquote}{\kern0pt}{\isacharbar}{\kern0pt}\ \isavar{X}{\isacharparenright}{\kern0pt}\ {\isacharequal}{\kern0pt}\ \isavar{sS}\ \isactrlbold v\isactrlsub {\isadigit{0}}\ {\isasymtriangleright}\ {\isasymupharpoonleft}\isaconst{gset{\isacharunderscore}{\kern0pt}sigW{\isachardot}{\kern0pt}gzTh}\ \isavar{sS}\ \isavar{X}}%
}%
\SNIP{Hybrids-Paper-Statements:thm:gzTh-subf-var+1-0}{%
\isakeywordONE{thm}\isamarkupfalse%
\ gzTh{\isacharunderscore}{\kern0pt}subf{\isacharunderscore}{\kern0pt}var%
\isanewline%
}%
\SNIP{Hybrids-Paper-Statements:thm:gzTh-subf-var+1-1}{%
\isa{{\isasymlbrakk}\isaconst{gset{\isacharunderscore}{\kern0pt}sigW}\ \isavar{sS}\ \isavar{sEq}\ \isavar{sMem}\ \isavar{sAll}\ \isavar{W}\ \isavar{HS}{\isacharsemicolon}{\kern0pt}\ {\isasymAnd}\isabound{i}{\isachardot}{\kern0pt}\ \isavar{{\isasymsigma}}\ \isabound{i}\ {\isacharequal}{\kern0pt}\ \isaconst{trmVar}\ {\isacharparenleft}{\kern0pt}\isavar{g}\ \isabound{i}{\isacharparenright}{\kern0pt}{\isasymrbrakk}\ {\isasymLongrightarrow}\ {\isacharparenleft}{\kern0pt}{\isasymdownharpoonleft}{\isacharparenright}{\kern0pt}\ \isavar{{\isasymsigma}}\ {\isacharbar}{\kern0pt}{\isacharbackquote}{\kern0pt}{\isacharbar}{\kern0pt}\ \isaconst{gset{\isacharunderscore}{\kern0pt}sigW{\isachardot}{\kern0pt}gzTh}\ \isavar{sS}\ \isavar{X}\ {\isacharequal}{\kern0pt}\ \isaconst{gset{\isacharunderscore}{\kern0pt}sigW{\isachardot}{\kern0pt}gzTh}\ \isavar{sS}\ {\isacharparenleft}{\kern0pt}\isavar{g}\ {\isacharbar}{\kern0pt}{\isacharbackquote}{\kern0pt}{\isacharbar}{\kern0pt}\ \isavar{X}{\isacharparenright}{\kern0pt}}%
}%
\SNIP{Hybrids-Paper-Statements:thm:gz-tr-ac+1-0}{%
\isakeywordONE{thm}\isamarkupfalse%
\ gz{\isacharunderscore}{\kern0pt}tr{\isacharunderscore}{\kern0pt}ac%
\isanewline%
}%
\SNIP{Hybrids-Paper-Statements:thm:gz-tr-ac+1-1}{%
\isa{\isaconst{gset{\isacharunderscore}{\kern0pt}sigW}\ \isavar{sS}\ \isavar{sEq}\ \isavar{sMem}\ \isavar{sAll}\ \isavar{W}\ \isavar{HS}\ {\isasymLongrightarrow}\ \isaconst{gset{\isacharunderscore}{\kern0pt}ops{\isachardot}{\kern0pt}gz{\isacharunderscore}{\kern0pt}tr}\ \isavar{sEq}\ \isavar{sMem}\ \isavar{sAll}\ {\isacharparenleft}{\kern0pt}\isaconst{zf{\isacharunderscore}{\kern0pt}syntax{\isachardot}{\kern0pt}zf{\isacharunderscore}{\kern0pt}ac}\ {\isasymlbrace}\isaconst{roNot}{\isasymrbrace}\ {\isasymlbrace}\isaconst{roOr}{\isasymrbrace}\ {\isasymlbrace}\isaconst{roEq}{\isasymrbrace}\ {\isadigit{1}}{\isadigit{0}}\ {\isadigit{1}}{\isadigit{1}}{\isacharparenright}{\kern0pt}\ {\isacharequal}{\kern0pt}\ \isaconst{gset{\isacharunderscore}{\kern0pt}ops{\isachardot}{\kern0pt}gz{\isacharunderscore}{\kern0pt}ac{\isacharunderscore}{\kern0pt}tau}\ \isavar{sEq}\ \isavar{sMem}\ \isavar{sAll}}%
}%
\SNIP{Hybrids-Paper-Statements:thm:gz-tr-bsub-var+1-0}{%
\isakeywordONE{thm}\isamarkupfalse%
\ gz{\isacharunderscore}{\kern0pt}tr{\isacharunderscore}{\kern0pt}bsub{\isacharunderscore}{\kern0pt}var%
\isanewline%
}%
\SNIP{Hybrids-Paper-Statements:thm:gz-tr-bsub-var+1-1}{%
\isa{{\isasymlbrakk}\isaconst{gset{\isacharunderscore}{\kern0pt}sigW}\ \isavar{sS}\ \isavar{sEq}\ \isavar{sMem}\ \isavar{sAll}\ \isavar{W}\ \isavar{HS}{\isacharsemicolon}{\kern0pt}\ \isaconst{zf{\isacharunderscore}{\kern0pt}syntax{\isachardot}{\kern0pt}zz{\isacharunderscore}{\kern0pt}zwf}\ {\isasymlbrace}\isaconst{roNot}{\isasymrbrace}\ {\isasymlbrace}\isaconst{roOr}{\isasymrbrace}\ {\isasymlbrace}\isaconst{roEq}{\isasymrbrace}\ {\isadigit{1}}{\isadigit{0}}\ {\isadigit{1}}{\isadigit{1}}\ \isavar{b}{\isasymrbrakk}\ {\isasymLongrightarrow}\ \isaconst{gset{\isacharunderscore}{\kern0pt}ops{\isachardot}{\kern0pt}gz{\isacharunderscore}{\kern0pt}tr}\ \isavar{sEq}\ \isavar{sMem}\ \isavar{sAll}\ {\isacharparenleft}{\kern0pt}\isaconst{bsub}\ {\isacharparenleft}{\kern0pt}\isaconst{trmVar}\ \isavar{q}{\isacharparenright}{\kern0pt}\ \isavar{b}{\isacharparenright}{\kern0pt}\ {\isacharequal}{\kern0pt}\ \isaconst{bsub}\ {\isacharparenleft}{\kern0pt}\isaconst{trmVar}\ \isavar{q}{\isacharparenright}{\kern0pt}\ {\isacharparenleft}{\kern0pt}\isaconst{gset{\isacharunderscore}{\kern0pt}ops{\isachardot}{\kern0pt}gz{\isacharunderscore}{\kern0pt}tr}\ \isavar{sEq}\ \isavar{sMem}\ \isavar{sAll}\ \isavar{b}{\isacharparenright}{\kern0pt}}%
}%
\SNIP{Hybrids-Paper-Statements:thm:gz-tr-ext+1-0}{%
\isakeywordONE{thm}\isamarkupfalse%
\ gz{\isacharunderscore}{\kern0pt}tr{\isacharunderscore}{\kern0pt}ext%
\isanewline%
}%
\SNIP{Hybrids-Paper-Statements:thm:gz-tr-ext+1-1}{%
\isa{\isaconst{gset{\isacharunderscore}{\kern0pt}sigW}\ \isavar{sS}\ \isavar{sEq}\ \isavar{sMem}\ \isavar{sAll}\ \isavar{W}\ \isavar{HS}\ {\isasymLongrightarrow}\ \isaconst{gset{\isacharunderscore}{\kern0pt}ops{\isachardot}{\kern0pt}gz{\isacharunderscore}{\kern0pt}tr}\ \isavar{sEq}\ \isavar{sMem}\ \isavar{sAll}\ {\isacharparenleft}{\kern0pt}\isaconst{zf{\isacharunderscore}{\kern0pt}syntax{\isachardot}{\kern0pt}zf{\isacharunderscore}{\kern0pt}ext}\ {\isasymlbrace}\isaconst{roNot}{\isasymrbrace}\ {\isasymlbrace}\isaconst{roOr}{\isasymrbrace}\ {\isasymlbrace}\isaconst{roEq}{\isasymrbrace}\ {\isadigit{1}}{\isadigit{0}}\ {\isadigit{1}}{\isadigit{1}}{\isacharparenright}{\kern0pt}\ {\isacharequal}{\kern0pt}\ \isavar{sAll}\ {\isacharparenleft}{\kern0pt}\isactrlbold {\isasymlambda}\isavar{sAll}\ {\isacharparenleft}{\kern0pt}\isactrlbold {\isasymlambda}{\isacharparenleft}{\kern0pt}\isavar{sAll}\ {\isacharparenleft}{\kern0pt}\isactrlbold {\isasymlambda}{\isacharparenleft}{\kern0pt}\isavar{sMem}\ \isactrlbold v\isactrlsub {\isadigit{0}}\ {\isacharparenleft}{\kern0pt}\isaconst{trmVar}\ {\isadigit{2}}{\isacharparenright}{\kern0pt}\ \isactrlbold {\isasymlongleftrightarrow}\ \isavar{sMem}\ \isactrlbold v\isactrlsub {\isadigit{0}}\ {\isacharparenleft}{\kern0pt}\isaconst{trmVar}\ {\isadigit{1}}{\isacharparenright}{\kern0pt}{\isacharparenright}{\kern0pt}{\isacharparenright}{\kern0pt}\ \isactrlbold {\isasymlongrightarrow}\ \isavar{sEq}\ {\isacharparenleft}{\kern0pt}\isaconst{trmVar}\ {\isadigit{1}}{\isacharparenright}{\kern0pt}\ \isactrlbold v\isactrlsub {\isadigit{0}}{\isacharparenright}{\kern0pt}{\isacharparenright}{\kern0pt}{\isacharparenright}{\kern0pt}}%
}%
\SNIP{Hybrids-Paper-Statements:thm:gz-tr-lift+1-0}{%
\isakeywordONE{thm}\isamarkupfalse%
\ gz{\isacharunderscore}{\kern0pt}tr{\isacharunderscore}{\kern0pt}lift%
\isanewline%
}%
\SNIP{Hybrids-Paper-Statements:thm:gz-tr-lift+1-1}{%
\isa{{\isasymlbrakk}\isaconst{gset{\isacharunderscore}{\kern0pt}sigW}\ \isavar{sS}\ \isavar{sEq}\ \isavar{sMem}\ \isavar{sAll}\ \isavar{W}\ \isavar{HS}{\isacharsemicolon}{\kern0pt}\ \isaconst{zf{\isacharunderscore}{\kern0pt}syntax{\isachardot}{\kern0pt}zz{\isacharunderscore}{\kern0pt}zwf}\ {\isasymlbrace}\isaconst{roNot}{\isasymrbrace}\ {\isasymlbrace}\isaconst{roOr}{\isasymrbrace}\ {\isasymlbrace}\isaconst{roEq}{\isasymrbrace}\ {\isadigit{1}}{\isadigit{0}}\ {\isadigit{1}}{\isadigit{1}}\ \isavar{{\isasymphi}}{\isasymrbrakk}\ {\isasymLongrightarrow}\ \isaconst{gset{\isacharunderscore}{\kern0pt}ops{\isachardot}{\kern0pt}gz{\isacharunderscore}{\kern0pt}tr}\ \isavar{sEq}\ \isavar{sMem}\ \isavar{sAll}\ {\isacharparenleft}{\kern0pt}\isaconst{lift}\ \isavar{v}\ \isavar{n}\ \isavar{{\isasymphi}}{\isacharparenright}{\kern0pt}\ {\isacharequal}{\kern0pt}\ \isaconst{lift}\ \isavar{v}\ \isavar{n}\ {\isacharparenleft}{\kern0pt}\isaconst{gset{\isacharunderscore}{\kern0pt}ops{\isachardot}{\kern0pt}gz{\isacharunderscore}{\kern0pt}tr}\ \isavar{sEq}\ \isavar{sMem}\ \isavar{sAll}\ \isavar{{\isasymphi}}{\isacharparenright}{\kern0pt}}%
}%
\SNIP{Hybrids-Paper-Statements:thm:gz-tr-lift-fset+1-0}{%
\isakeywordONE{thm}\isamarkupfalse%
\ gz{\isacharunderscore}{\kern0pt}tr{\isacharunderscore}{\kern0pt}lift{\isacharunderscore}{\kern0pt}fset%
\isanewline%
}%
\SNIP{Hybrids-Paper-Statements:thm:gz-tr-lift-fset+1-1}{%
\isa{{\isasymlbrakk}\isaconst{gset{\isacharunderscore}{\kern0pt}sigW}\ \isavar{sS}\ \isavar{sEq}\ \isavar{sMem}\ \isavar{sAll}\ \isavar{W}\ \isavar{HS}{\isacharsemicolon}{\kern0pt}\ {\isasymAnd}\isabound{{\isasympsi}}{\isachardot}{\kern0pt}\ \isabound{{\isasympsi}}\ {\isacharbar}{\kern0pt}{\isasymin}{\isacharbar}{\kern0pt}\ \isavar{{\isasymGamma}}\ {\isasymLongrightarrow}\ \isaconst{zf{\isacharunderscore}{\kern0pt}syntax{\isachardot}{\kern0pt}zz{\isacharunderscore}{\kern0pt}zwf}\ {\isasymlbrace}\isaconst{roNot}{\isasymrbrace}\ {\isasymlbrace}\isaconst{roOr}{\isasymrbrace}\ {\isasymlbrace}\isaconst{roEq}{\isasymrbrace}\ {\isadigit{1}}{\isadigit{0}}\ {\isadigit{1}}{\isadigit{1}}\ \isabound{{\isasympsi}}{\isasymrbrakk}\ {\isasymLongrightarrow}\ \isaconst{gset{\isacharunderscore}{\kern0pt}ops{\isachardot}{\kern0pt}gz{\isacharunderscore}{\kern0pt}tr}\ \isavar{sEq}\ \isavar{sMem}\ \isavar{sAll}\ {\isacharbar}{\kern0pt}{\isacharbackquote}{\kern0pt}{\isacharbar}{\kern0pt}\ \isaconst{lift}\ \isavar{v}\ \isavar{n}\ \isavar{{\isasymGamma}}\ {\isacharequal}{\kern0pt}\ \isaconst{lift}\ \isavar{v}\ \isavar{n}\ {\isacharparenleft}{\kern0pt}\isaconst{gset{\isacharunderscore}{\kern0pt}ops{\isachardot}{\kern0pt}gz{\isacharunderscore}{\kern0pt}tr}\ \isavar{sEq}\ \isavar{sMem}\ \isavar{sAll}\ {\isacharbar}{\kern0pt}{\isacharbackquote}{\kern0pt}{\isacharbar}{\kern0pt}\ \isavar{{\isasymGamma}}{\isacharparenright}{\kern0pt}}%
}%
\SNIP{Hybrids-Paper-Statements:thm:gz-tr-rep+1-0}{%
\isakeywordONE{thm}\isamarkupfalse%
\ gz{\isacharunderscore}{\kern0pt}tr{\isacharunderscore}{\kern0pt}rep%
\isanewline%
}%
\SNIP{Hybrids-Paper-Statements:thm:gz-tr-rep+1-1}{%
\isa{{\isasymlbrakk}\isaconst{gset{\isacharunderscore}{\kern0pt}sigW}\ \isavar{sS}\ \isavar{sEq}\ \isavar{sMem}\ \isavar{sAll}\ \isavar{W}\ \isavar{HS}{\isacharsemicolon}{\kern0pt}\ \isaconst{zf{\isacharunderscore}{\kern0pt}syntax{\isachardot}{\kern0pt}zz{\isacharunderscore}{\kern0pt}zwf}\ {\isasymlbrace}\isaconst{roNot}{\isasymrbrace}\ {\isasymlbrace}\isaconst{roOr}{\isasymrbrace}\ {\isasymlbrace}\isaconst{roEq}{\isasymrbrace}\ {\isadigit{1}}{\isadigit{0}}\ {\isadigit{1}}{\isadigit{1}}\ \isavar{{\isasymphi}}{\isasymrbrakk}\ {\isasymLongrightarrow}\ \isaconst{gset{\isacharunderscore}{\kern0pt}ops{\isachardot}{\kern0pt}gz{\isacharunderscore}{\kern0pt}tr}\ \isavar{sEq}\ \isavar{sMem}\ \isavar{sAll}\ {\isacharparenleft}{\kern0pt}\isaconst{zf{\isacharunderscore}{\kern0pt}syntax{\isachardot}{\kern0pt}zf{\isacharunderscore}{\kern0pt}rep}\ {\isasymlbrace}\isaconst{roNot}{\isasymrbrace}\ {\isasymlbrace}\isaconst{roOr}{\isasymrbrace}\ {\isasymlbrace}\isaconst{roEq}{\isasymrbrace}\ {\isadigit{1}}{\isadigit{0}}\ {\isadigit{1}}{\isadigit{1}}\ \isavar{{\isasymphi}}{\isacharparenright}{\kern0pt}\ {\isacharequal}{\kern0pt}\ \isaconst{gset{\isacharunderscore}{\kern0pt}ops{\isachardot}{\kern0pt}gz{\isacharunderscore}{\kern0pt}rep{\isacharunderscore}{\kern0pt}tau}\ \isavar{sEq}\ \isavar{sMem}\ \isavar{sAll}\ {\isacharparenleft}{\kern0pt}\isaconst{gset{\isacharunderscore}{\kern0pt}ops{\isachardot}{\kern0pt}gz{\isacharunderscore}{\kern0pt}tr}\ \isavar{sEq}\ \isavar{sMem}\ \isavar{sAll}\ \isavar{{\isasymphi}}{\isacharparenright}{\kern0pt}}%
}%
\SNIP{Hybrids-Paper-Statements:thm:gz-tr-sub1-var+1-0}{%
\isakeywordONE{thm}\isamarkupfalse%
\ gz{\isacharunderscore}{\kern0pt}tr{\isacharunderscore}{\kern0pt}sub{\isadigit{1}}{\isacharunderscore}{\kern0pt}var%
\isanewline%
}%
\SNIP{Hybrids-Paper-Statements:thm:gz-tr-sub1-var+1-1}{%
\isa{{\isasymlbrakk}\isaconst{gset{\isacharunderscore}{\kern0pt}sigW}\ \isavar{sS}\ \isavar{sEq}\ \isavar{sMem}\ \isavar{sAll}\ \isavar{W}\ \isavar{HS}{\isacharsemicolon}{\kern0pt}\ \isaconst{zf{\isacharunderscore}{\kern0pt}syntax{\isachardot}{\kern0pt}zz{\isacharunderscore}{\kern0pt}zwf}\ {\isasymlbrace}\isaconst{roNot}{\isasymrbrace}\ {\isasymlbrace}\isaconst{roOr}{\isasymrbrace}\ {\isasymlbrace}\isaconst{roEq}{\isasymrbrace}\ {\isadigit{1}}{\isadigit{0}}\ {\isadigit{1}}{\isadigit{1}}\ \isavar{{\isasymphi}}{\isasymrbrakk}\ {\isasymLongrightarrow}\ \isaconst{gset{\isacharunderscore}{\kern0pt}ops{\isachardot}{\kern0pt}gz{\isacharunderscore}{\kern0pt}tr}\ \isavar{sEq}\ \isavar{sMem}\ \isavar{sAll}\ {\isacharparenleft}{\kern0pt}{\isacharbrackleft}{\kern0pt}\isavar{i}{\isasymZpinj}\isaconst{trmVar}\ \isavar{q}{\isacharbrackright}{\kern0pt}\isavar{{\isasymphi}}{\isacharparenright}{\kern0pt}\ {\isacharequal}{\kern0pt}\ {\isacharbrackleft}{\kern0pt}\isavar{i}{\isasymZpinj}\isaconst{trmVar}\ \isavar{q}{\isacharbrackright}{\kern0pt}\isaconst{gset{\isacharunderscore}{\kern0pt}ops{\isachardot}{\kern0pt}gz{\isacharunderscore}{\kern0pt}tr}\ \isavar{sEq}\ \isavar{sMem}\ \isavar{sAll}\ \isavar{{\isasymphi}}}%
}%
\SNIP{Hybrids-Paper-Statements:thm:gz-tr-subf+1-0}{%
\isakeywordONE{thm}\isamarkupfalse%
\ gz{\isacharunderscore}{\kern0pt}tr{\isacharunderscore}{\kern0pt}subf%
\isanewline%
}%
\SNIP{Hybrids-Paper-Statements:thm:gz-tr-subf+1-1}{%
\isa{{\isasymlbrakk}\isaconst{gset{\isacharunderscore}{\kern0pt}sigW}\ \isavar{sS}\ \isavar{sEq}\ \isavar{sMem}\ \isavar{sAll}\ \isavar{W}\ \isavar{HS}{\isacharsemicolon}{\kern0pt}\ \isaconst{zf{\isacharunderscore}{\kern0pt}syntax{\isachardot}{\kern0pt}zz{\isacharunderscore}{\kern0pt}zwf}\ {\isasymlbrace}\isaconst{roNot}{\isasymrbrace}\ {\isasymlbrace}\isaconst{roOr}{\isasymrbrace}\ {\isasymlbrace}\isaconst{roEq}{\isasymrbrace}\ {\isadigit{1}}{\isadigit{0}}\ {\isadigit{1}}{\isadigit{1}}\ \isavar{{\isasymphi}}{\isacharsemicolon}{\kern0pt}\ {\isasymAnd}\isabound{i}{\isachardot}{\kern0pt}\ \isaconst{free}\ \isabound{i}\ \isavar{{\isasymphi}}\ {\isasymLongrightarrow}\ {\isasymexists}\isabound{q}{\isachardot}{\kern0pt}\ \isavar{{\isasymsigma}}\ \isabound{i}\ {\isacharequal}{\kern0pt}\ \isaconst{trmVar}\ \isabound{q}{\isasymrbrakk}\ {\isasymLongrightarrow}\ \isaconst{gset{\isacharunderscore}{\kern0pt}ops{\isachardot}{\kern0pt}gz{\isacharunderscore}{\kern0pt}tr}\ \isavar{sEq}\ \isavar{sMem}\ \isavar{sAll}\ {\isacharparenleft}{\kern0pt}\isavar{{\isasymsigma}}\ {\isasymdownharpoonleft}\ \isavar{{\isasymphi}}{\isacharparenright}{\kern0pt}\ {\isacharequal}{\kern0pt}\ \isavar{{\isasymsigma}}\ {\isasymdownharpoonleft}\ \isaconst{gset{\isacharunderscore}{\kern0pt}ops{\isachardot}{\kern0pt}gz{\isacharunderscore}{\kern0pt}tr}\ \isavar{sEq}\ \isavar{sMem}\ \isavar{sAll}\ \isavar{{\isasymphi}}}%
}%
\SNIP{Hybrids-Paper-Statements:context:omega-model+1-0}{%
\isakeywordONE{context}\isamarkupfalse%
\ omega{\isacharunderscore}{\kern0pt}model%
}%
\SNIP{Hybrids-Paper-Statements:thm:ati-M-sound+1-0}{%
\isakeywordONE{thm}\isamarkupfalse%
\ ati{\isacharunderscore}{\kern0pt}M{\isacharunderscore}{\kern0pt}sound%
\isanewline%
}%
\SNIP{Hybrids-Paper-Statements:thm:ati-M-sound+1-1}{%
\isa{{\isasymlbrakk}\isaconst{omega{\isacharunderscore}{\kern0pt}model}\ \isavar{M}{\isacharsemicolon}{\kern0pt}\ \isavar{M}\ {\isacharparenleft}{\kern0pt}\isactrlbold A\ \isactrlbold {\isasymcdot}\ {\isacharparenleft}{\kern0pt}\isactrlbold {\isasymlambda}{\isacharparenleft}{\kern0pt}{\isacharparenleft}{\kern0pt}{\isasymupharpoonleft}\isavar{u}{\isacharparenright}{\kern0pt}\ \isactrlbold {\isasymcdot}\ \isactrlbold v\isactrlsub {\isadigit{0}}\ \isactrlbold B{\isacharparenright}{\kern0pt}{\isacharparenright}{\kern0pt}{\isacharparenright}{\kern0pt}\ {\isasymlbrace}\isaconst{True}{\isasymrbrace}{\isasymrbrakk}\ {\isasymLongrightarrow}\ \isavar{M}\ {\isacharparenleft}{\kern0pt}\isactrlbold A\ \isactrlbold {\isasymcdot}\ \isavar{u}\ \isactrlbold B{\isacharparenright}{\kern0pt}\ {\isasymlbrace}\isaconst{True}{\isasymrbrace}}%
}%
\SNIP{Hybrids-Paper-Statements:context:semiring-bits+1-0}{%
\isakeywordONE{context}\isamarkupfalse%
\ semiring{\isacharunderscore}{\kern0pt}bits%
}%
\SNIP{Hybrids-Paper-Statements:thm:bit-eq-iff+1-0}{%
\isakeywordONE{thm}\isamarkupfalse%
\ bit{\isacharunderscore}{\kern0pt}eq{\isacharunderscore}{\kern0pt}iff%
\isanewline%
}%
\SNIP{Hybrids-Paper-Statements:thm:bit-eq-iff+1-1}{%
\isa{\isaconst{class{\isachardot}{\kern0pt}semiring{\isacharunderscore}{\kern0pt}bits}\ \isavar{plus}\ \isavar{minus}\ \isavar{zero}\ \isavar{times}\ \isavar{one}\ \isavar{divide}\ \isavar{modulo}\ \isavar{bit}\ {\isasymLongrightarrow}\ {\isacharparenleft}{\kern0pt}\isavar{a}\ {\isacharequal}{\kern0pt}\ \isavar{b}{\isacharparenright}{\kern0pt}\ {\isacharequal}{\kern0pt}\ {\isacharparenleft}{\kern0pt}{\isasymforall}\isabound{n}{\isachardot}{\kern0pt}\ \isaconst{semiring{\isacharunderscore}{\kern0pt}bits{\isachardot}{\kern0pt}possible{\isacharunderscore}{\kern0pt}bit}\ \isavar{plus}\ \isavar{zero}\ \isavar{times}\ \isavar{one}\ TYPE{\isacharparenleft}{\kern0pt}\isatvar{{\isacharprime}{\kern0pt}a}{\isacharparenright}{\kern0pt}\ \isabound{n}\ {\isasymlongrightarrow}\ \isavar{bit}\ \isavar{a}\ \isabound{n}\ {\isacharequal}{\kern0pt}\ \isavar{bit}\ \isavar{b}\ \isabound{n}{\isacharparenright}{\kern0pt}}%
}%
\SNIP{Hybrids-Paper-Statements:context:gzcm-lfp+1-0}{%
\isakeywordONE{context}\isamarkupfalse%
\ gzcm{\isacharunderscore}{\kern0pt}lfp%
}%
\SNIP{Hybrids-Paper-Statements:thm:cE-det+1-0}{%
\isakeywordONE{thm}\isamarkupfalse%
\ cE{\isacharunderscore}{\kern0pt}det%
\isanewline%
}%
\SNIP{Hybrids-Paper-Statements:thm:cE-det+1-1}{%
\isa{\isaconst{gzcm{\isacharunderscore}{\kern0pt}lfp}\ \isavar{mem}\ \isavar{memp}\ \isavar{mpair}\ \isavar{muni}\ \isavar{mpow}\ \isavar{mrep}\ \isavar{msep}\ \isavar{momg}\ \isavar{mch}\ \isavar{gzh}\ \isavar{gzv}\ \isavar{ClsE}\ {\isasymLongrightarrow}\ \isavar{ClsE}\ {\isacharparenleft}{\kern0pt}{\isasymlambda}\isabound{{\isasymrho}}\ \isabound{t}\ \isabound{w}{\isachardot}{\kern0pt}\ \isavar{gzh}\ \isabound{{\isasymrho}}\ \isabound{t}\ \isabound{w}\ {\isasymand}\ {\isacharparenleft}{\kern0pt}{\isasymforall}\isabound{w{\isacharprime}{\kern0pt}}{\isachardot}{\kern0pt}\ \isavar{gzh}\ \isabound{{\isasymrho}}\ \isabound{t}\ \isabound{w{\isacharprime}{\kern0pt}}\ {\isasymlongrightarrow}\ \isabound{w{\isacharprime}{\kern0pt}}\ {\isacharequal}{\kern0pt}\ \isabound{w}{\isacharparenright}{\kern0pt}\ {\isasymand}\ {\isacharparenleft}{\kern0pt}{\isasymforall}\isabound{r}{\isachardot}{\kern0pt}\ {\isasymnot}\ \isavar{gzv}\ \isabound{{\isasymrho}}\ \isabound{t}\ \isabound{r}{\isacharparenright}{\kern0pt}{\isacharparenright}{\kern0pt}\ {\isacharparenleft}{\kern0pt}{\isasymlambda}\isabound{{\isasymrho}}\ \isabound{t}\ \isabound{r}{\isachardot}{\kern0pt}\ \isavar{gzv}\ \isabound{{\isasymrho}}\ \isabound{t}\ \isabound{r}\ {\isasymand}\ {\isacharparenleft}{\kern0pt}{\isasymforall}\isabound{r{\isacharprime}{\kern0pt}}{\isachardot}{\kern0pt}\ \isavar{gzv}\ \isabound{{\isasymrho}}\ \isabound{t}\ \isabound{r{\isacharprime}{\kern0pt}}\ {\isasymlongrightarrow}\ \isabound{r{\isacharprime}{\kern0pt}}\ {\isacharequal}{\kern0pt}\ \isabound{r}{\isacharparenright}{\kern0pt}\ {\isasymand}\ {\isacharparenleft}{\kern0pt}{\isasymforall}\isabound{w}{\isachardot}{\kern0pt}\ {\isasymnot}\ \isavar{gzh}\ \isabound{{\isasymrho}}\ \isabound{t}\ \isabound{w}{\isacharparenright}{\kern0pt}{\isacharparenright}{\kern0pt}}%
}%
\SNIP{Hybrids-Paper-Statements:thm:cE-least-h+1-0}{%
\isakeywordONE{thm}\isamarkupfalse%
\ cE{\isacharunderscore}{\kern0pt}least{\isacharunderscore}{\kern0pt}h%
\isanewline%
}%
\SNIP{Hybrids-Paper-Statements:thm:cE-least-h+1-1}{%
\isa{{\isasymlbrakk}\isaconst{gzcm{\isacharunderscore}{\kern0pt}lfp}\ \isavar{mem}\ \isavar{memp}\ \isavar{mpair}\ \isavar{muni}\ \isavar{mpow}\ \isavar{mrep}\ \isavar{msep}\ \isavar{momg}\ \isavar{mch}\ \isavar{gzh}\ \isavar{gzv}\ \isavar{ClsE}{\isacharsemicolon}{\kern0pt}\ \isavar{ClsE}\ \isavar{H}\ \isavar{V}{\isacharsemicolon}{\kern0pt}\ {\isasymAnd}\isabound{{\isasymrho}}\ \isabound{t}\ \isabound{w}{\isachardot}{\kern0pt}\ \isaconst{gzf{\isacharunderscore}{\kern0pt}frm{\isachardot}{\kern0pt}gzOpH}\ \isavar{H}\ \isavar{V}\ \isabound{{\isasymrho}}\ \isabound{t}\ \isabound{w}\ {\isasymLongrightarrow}\ \isavar{H}\ \isabound{{\isasymrho}}\ \isabound{t}\ \isabound{w}{\isacharsemicolon}{\kern0pt}\ {\isasymAnd}\isabound{{\isasymrho}}\ \isabound{t}\ \isabound{r}{\isachardot}{\kern0pt}\ \isaconst{gzf{\isacharunderscore}{\kern0pt}frm{\isachardot}{\kern0pt}gzOpV}\ \isavar{mem}\ \isavar{memp}\ \isavar{mpair}\ \isavar{muni}\ \isavar{mpow}\ \isavar{mrep}\ \isavar{msep}\ \isavar{momg}\ \isavar{mch}\ \isavar{H}\ \isavar{V}\ \isabound{{\isasymrho}}\ \isabound{t}\ \isabound{r}\ {\isasymLongrightarrow}\ \isavar{V}\ \isabound{{\isasymrho}}\ \isabound{t}\ \isabound{r}{\isacharsemicolon}{\kern0pt}\ \isavar{gzh}\ \isavar{{\isasymrho}}\ \isavar{t}\ \isavar{w}{\isasymrbrakk}\ {\isasymLongrightarrow}\ \isavar{H}\ \isavar{{\isasymrho}}\ \isavar{t}\ \isavar{w}}%
}%
\SNIP{Hybrids-Paper-Statements:thm:cE-least-v+1-0}{%
\isakeywordONE{thm}\isamarkupfalse%
\ cE{\isacharunderscore}{\kern0pt}least{\isacharunderscore}{\kern0pt}v%
\isanewline%
}%
\SNIP{Hybrids-Paper-Statements:thm:cE-least-v+1-1}{%
\isa{{\isasymlbrakk}\isaconst{gzcm{\isacharunderscore}{\kern0pt}lfp}\ \isavar{mem}\ \isavar{memp}\ \isavar{mpair}\ \isavar{muni}\ \isavar{mpow}\ \isavar{mrep}\ \isavar{msep}\ \isavar{momg}\ \isavar{mch}\ \isavar{gzh}\ \isavar{gzv}\ \isavar{ClsE}{\isacharsemicolon}{\kern0pt}\ \isavar{ClsE}\ \isavar{H}\ \isavar{V}{\isacharsemicolon}{\kern0pt}\ {\isasymAnd}\isabound{{\isasymrho}}\ \isabound{t}\ \isabound{w}{\isachardot}{\kern0pt}\ \isaconst{gzf{\isacharunderscore}{\kern0pt}frm{\isachardot}{\kern0pt}gzOpH}\ \isavar{H}\ \isavar{V}\ \isabound{{\isasymrho}}\ \isabound{t}\ \isabound{w}\ {\isasymLongrightarrow}\ \isavar{H}\ \isabound{{\isasymrho}}\ \isabound{t}\ \isabound{w}{\isacharsemicolon}{\kern0pt}\ {\isasymAnd}\isabound{{\isasymrho}}\ \isabound{t}\ \isabound{r}{\isachardot}{\kern0pt}\ \isaconst{gzf{\isacharunderscore}{\kern0pt}frm{\isachardot}{\kern0pt}gzOpV}\ \isavar{mem}\ \isavar{memp}\ \isavar{mpair}\ \isavar{muni}\ \isavar{mpow}\ \isavar{mrep}\ \isavar{msep}\ \isavar{momg}\ \isavar{mch}\ \isavar{H}\ \isavar{V}\ \isabound{{\isasymrho}}\ \isabound{t}\ \isabound{r}\ {\isasymLongrightarrow}\ \isavar{V}\ \isabound{{\isasymrho}}\ \isabound{t}\ \isabound{r}{\isacharsemicolon}{\kern0pt}\ \isavar{gzv}\ \isavar{{\isasymrho}}\ \isavar{t}\ \isavar{r}{\isasymrbrakk}\ {\isasymLongrightarrow}\ \isavar{V}\ \isavar{{\isasymrho}}\ \isavar{t}\ \isavar{r}}%
}%
\SNIP{Hybrids-Paper-Statements:thm:cE-slR+1-0}{%
\isakeywordONE{thm}\isamarkupfalse%
\ cE{\isacharunderscore}{\kern0pt}slR%
\isanewline%
}%
\SNIP{Hybrids-Paper-Statements:thm:cE-slR+1-1}{%
\isa{\isaconst{gzcm{\isacharunderscore}{\kern0pt}lfp}\ \isavar{mem}\ \isavar{memp}\ \isavar{mpair}\ \isavar{muni}\ \isavar{mpow}\ \isavar{mrep}\ \isavar{msep}\ \isavar{momg}\ \isavar{mch}\ \isavar{gzh}\ \isavar{gzv}\ \isavar{ClsE}\ {\isasymLongrightarrow}\ \isavar{ClsE}\ {\isacharparenleft}{\kern0pt}{\isasymlambda}\isabound{{\isasymrho}}\ \isabound{t}\ \isabound{w}{\isachardot}{\kern0pt}\ \isavar{gzh}\ \isabound{{\isasymrho}}\ \isabound{t}\ \isabound{w}\ {\isasymand}\ {\isacharparenleft}{\kern0pt}{\isasymforall}\isabound{{\isasymsigma}}\ \isabound{{\isasymrho}{\isadigit{0}}}{\isachardot}{\kern0pt}\ \isaconst{gz{\isacharunderscore}{\kern0pt}fp{\isachardot}{\kern0pt}okR}\ \isabound{{\isasymsigma}}\ \isabound{{\isasymrho}{\isadigit{0}}}\ \isabound{{\isasymrho}}\ {\isasymlongrightarrow}\ \isavar{gzh}\ \isabound{{\isasymrho}{\isadigit{0}}}\ {\isacharparenleft}{\kern0pt}\isabound{{\isasymsigma}}\ {\isasymdownharpoonleft}\ \isabound{t}{\isacharparenright}{\kern0pt}\ {\isacharparenleft}{\kern0pt}\isaconst{xsubf}\ \isabound{{\isasymsigma}}\ \isabound{w}{\isacharparenright}{\kern0pt}{\isacharparenright}{\kern0pt}{\isacharparenright}{\kern0pt}\ {\isacharparenleft}{\kern0pt}{\isasymlambda}\isabound{{\isasymrho}}\ \isabound{t}\ \isabound{r}{\isachardot}{\kern0pt}\ \isavar{gzv}\ \isabound{{\isasymrho}}\ \isabound{t}\ \isabound{r}\ {\isasymand}\ {\isacharparenleft}{\kern0pt}{\isasymforall}\isabound{{\isasymsigma}}\ \isabound{{\isasymrho}{\isadigit{0}}}{\isachardot}{\kern0pt}\ \isaconst{gz{\isacharunderscore}{\kern0pt}fp{\isachardot}{\kern0pt}okR}\ \isabound{{\isasymsigma}}\ \isabound{{\isasymrho}{\isadigit{0}}}\ \isabound{{\isasymrho}}\ {\isasymlongrightarrow}\ \isavar{gzv}\ \isabound{{\isasymrho}{\isadigit{0}}}\ {\isacharparenleft}{\kern0pt}\isabound{{\isasymsigma}}\ {\isasymdownharpoonleft}\ \isabound{t}{\isacharparenright}{\kern0pt}\ \isabound{r}{\isacharparenright}{\kern0pt}{\isacharparenright}{\kern0pt}}%
}%
\SNIP{Hybrids-Paper-Statements:thm:cE-slV+1-0}{%
\isakeywordONE{thm}\isamarkupfalse%
\ cE{\isacharunderscore}{\kern0pt}slV%
\isanewline%
}%
\SNIP{Hybrids-Paper-Statements:thm:cE-slV+1-1}{%
\isa{\isaconst{gzcm{\isacharunderscore}{\kern0pt}lfp}\ \isavar{mem}\ \isavar{memp}\ \isavar{mpair}\ \isavar{muni}\ \isavar{mpow}\ \isavar{mrep}\ \isavar{msep}\ \isavar{momg}\ \isavar{mch}\ \isavar{gzh}\ \isavar{gzv}\ \isavar{ClsE}\ {\isasymLongrightarrow}\ \isavar{ClsE}\ {\isacharparenleft}{\kern0pt}{\isasymlambda}\isabound{{\isasymrho}}\ \isabound{t}\ \isabound{w}{\isachardot}{\kern0pt}\ \isavar{gzh}\ \isabound{{\isasymrho}}\ \isabound{t}\ \isabound{w}\ {\isasymand}\ {\isacharparenleft}{\kern0pt}{\isasymforall}\isabound{{\isasymsigma}}\ \isabound{{\isasymrho}{\isadigit{0}}}{\isachardot}{\kern0pt}\ \isaconst{gz{\isacharunderscore}{\kern0pt}fp{\isachardot}{\kern0pt}okV}\ \isavar{gzv}\ \isabound{{\isasymsigma}}\ \isabound{{\isasymrho}{\isadigit{0}}}\ \isabound{{\isasymrho}}\ {\isasymlongrightarrow}\ \isavar{gzh}\ \isabound{{\isasymrho}{\isadigit{0}}}\ {\isacharparenleft}{\kern0pt}\isabound{{\isasymsigma}}\ {\isasymdownharpoonleft}\ \isabound{t}{\isacharparenright}{\kern0pt}\ {\isacharparenleft}{\kern0pt}\isaconst{xsubf}\ \isabound{{\isasymsigma}}\ \isabound{w}{\isacharparenright}{\kern0pt}{\isacharparenright}{\kern0pt}{\isacharparenright}{\kern0pt}\ {\isacharparenleft}{\kern0pt}{\isasymlambda}\isabound{{\isasymrho}}\ \isabound{t}\ \isabound{r}{\isachardot}{\kern0pt}\ \isavar{gzv}\ \isabound{{\isasymrho}}\ \isabound{t}\ \isabound{r}\ {\isasymand}\ {\isacharparenleft}{\kern0pt}{\isasymforall}\isabound{{\isasymsigma}}\ \isabound{{\isasymrho}{\isadigit{0}}}{\isachardot}{\kern0pt}\ \isaconst{gz{\isacharunderscore}{\kern0pt}fp{\isachardot}{\kern0pt}okV}\ \isavar{gzv}\ \isabound{{\isasymsigma}}\ \isabound{{\isasymrho}{\isadigit{0}}}\ \isabound{{\isasymrho}}\ {\isasymlongrightarrow}\ \isavar{gzv}\ \isabound{{\isasymrho}{\isadigit{0}}}\ {\isacharparenleft}{\kern0pt}\isabound{{\isasymsigma}}\ {\isasymdownharpoonleft}\ \isabound{t}{\isacharparenright}{\kern0pt}\ \isabound{r}{\isacharparenright}{\kern0pt}{\isacharparenright}{\kern0pt}}%
}%
\SNIP{Hybrids-Paper-Statements:thm:cE-slout+1-0}{%
\isakeywordONE{thm}\isamarkupfalse%
\ cE{\isacharunderscore}{\kern0pt}slout%
\isanewline%
}%
\SNIP{Hybrids-Paper-Statements:thm:cE-slout+1-1}{%
\isa{\isaconst{gzcm{\isacharunderscore}{\kern0pt}lfp}\ \isavar{mem}\ \isavar{memp}\ \isavar{mpair}\ \isavar{muni}\ \isavar{mpow}\ \isavar{mrep}\ \isavar{msep}\ \isavar{momg}\ \isavar{mch}\ \isavar{gzh}\ \isavar{gzv}\ \isavar{ClsE}\ {\isasymLongrightarrow}\ \isavar{ClsE}\ {\isacharparenleft}{\kern0pt}{\isasymlambda}\isabound{{\isasymrho}}\ \isabound{t}\ \isabound{w}{\isachardot}{\kern0pt}\ \isavar{gzh}\ \isabound{{\isasymrho}}\ \isabound{t}\ \isabound{w}\ {\isasymand}\ \isaconst{gz{\isacharunderscore}{\kern0pt}fp{\isachardot}{\kern0pt}slHn}\ \isavar{gzh}\ \isavar{gzv}\ \isabound{{\isasymrho}}\ \isabound{t}\ \isabound{w}{\isacharparenright}{\kern0pt}\ {\isacharparenleft}{\kern0pt}{\isasymlambda}\isabound{{\isasymrho}}\ \isabound{t}\ \isabound{r}{\isachardot}{\kern0pt}\ \isavar{gzv}\ \isabound{{\isasymrho}}\ \isabound{t}\ \isabound{r}\ {\isasymand}\ \isaconst{gz{\isacharunderscore}{\kern0pt}fp{\isachardot}{\kern0pt}slVn}\ \isavar{gzv}\ \isabound{{\isasymrho}}\ \isabound{t}\ \isabound{r}{\isacharparenright}{\kern0pt}}%
}%
\SNIP{Hybrids-Paper-Statements:thm:cm-SL+1-0}{%
\isakeywordONE{thm}\isamarkupfalse%
\ cm{\isacharunderscore}{\kern0pt}SL%
\isanewline%
}%
\SNIP{Hybrids-Paper-Statements:thm:cm-SL+1-1}{%
\isa{{\isasymlbrakk}\isaconst{gzcm{\isacharunderscore}{\kern0pt}lfp}\ \isavar{mem}\ \isavar{memp}\ \isavar{mpair}\ \isavar{muni}\ \isavar{mpow}\ \isavar{mrep}\ \isavar{msep}\ \isavar{momg}\ \isavar{mch}\ \isavar{gzh}\ \isavar{gzv}\ \isavar{ClsE}{\isacharsemicolon}{\kern0pt}\ \isaconst{gz{\isacharunderscore}{\kern0pt}fp{\isachardot}{\kern0pt}okV}\ \isavar{gzv}\ \isavar{{\isasymsigma}}\ \isavar{{\isasymrho}{\isadigit{0}}{\isachardot}{\kern0pt}{\isadigit{0}}}\ \isavar{{\isasymrho}}{\isasymrbrakk}\ {\isasymLongrightarrow}\ \isavar{gzv}\ \isavar{{\isasymrho}{\isadigit{0}}{\isachardot}{\kern0pt}{\isadigit{0}}}\ {\isacharparenleft}{\kern0pt}\isavar{{\isasymsigma}}\ {\isasymdownharpoonleft}\ \isavar{t}{\isacharparenright}{\kern0pt}\ \isavar{r}\ {\isacharequal}{\kern0pt}\ \isavar{gzv}\ \isavar{{\isasymrho}}\ \isavar{t}\ \isavar{r}}%
}%
\SNIP{Hybrids-Paper-Statements:thm:cm-det-excl+1-0}{%
\isakeywordONE{thm}\isamarkupfalse%
\ cm{\isacharunderscore}{\kern0pt}det{\isacharunderscore}{\kern0pt}excl%
\isanewline%
}%
\SNIP{Hybrids-Paper-Statements:thm:cm-det-excl+1-1}{%
\isa{{\isasymlbrakk}\isaconst{gzcm{\isacharunderscore}{\kern0pt}lfp}\ \isavar{mem}\ \isavar{memp}\ \isavar{mpair}\ \isavar{muni}\ \isavar{mpow}\ \isavar{mrep}\ \isavar{msep}\ \isavar{momg}\ \isavar{mch}\ \isavar{gzh}\ \isavar{gzv}\ \isavar{ClsE}{\isacharsemicolon}{\kern0pt}\ \isavar{gzh}\ \isavar{{\isasymrho}}\ \isavar{t}\ \isavar{w}{\isasymrbrakk}\ {\isasymLongrightarrow}\ {\isacharparenleft}{\kern0pt}{\isasymforall}\isabound{w{\isacharprime}{\kern0pt}}{\isachardot}{\kern0pt}\ \isavar{gzh}\ \isavar{{\isasymrho}}\ \isavar{t}\ \isabound{w{\isacharprime}{\kern0pt}}\ {\isasymlongrightarrow}\ \isabound{w{\isacharprime}{\kern0pt}}\ {\isacharequal}{\kern0pt}\ \isavar{w}{\isacharparenright}{\kern0pt}\ {\isasymand}\ {\isacharparenleft}{\kern0pt}{\isasymforall}\isabound{r}{\isachardot}{\kern0pt}\ {\isasymnot}\ \isavar{gzv}\ \isavar{{\isasymrho}}\ \isavar{t}\ \isabound{r}{\isacharparenright}{\kern0pt}\isasep\isanewline%
}%
\SNIP{Hybrids-Paper-Statements:thm:cm-det-excl+1-2}{%
{\isasymlbrakk}\isaconst{gzcm{\isacharunderscore}{\kern0pt}lfp}\ \isavar{mem}\ \isavar{memp}\ \isavar{mpair}\ \isavar{muni}\ \isavar{mpow}\ \isavar{mrep}\ \isavar{msep}\ \isavar{momg}\ \isavar{mch}\ \isavar{gzh}\ \isavar{gzv}\ \isavar{ClsE}{\isacharsemicolon}{\kern0pt}\ \isavar{gzv}\ \isavar{{\isasymrho}}\ \isavar{t}\ \isavar{r}{\isasymrbrakk}\ {\isasymLongrightarrow}\ {\isacharparenleft}{\kern0pt}{\isasymforall}\isabound{r{\isacharprime}{\kern0pt}}{\isachardot}{\kern0pt}\ \isavar{gzv}\ \isavar{{\isasymrho}}\ \isavar{t}\ \isabound{r{\isacharprime}{\kern0pt}}\ {\isasymlongrightarrow}\ \isabound{r{\isacharprime}{\kern0pt}}\ {\isacharequal}{\kern0pt}\ \isavar{r}{\isacharparenright}{\kern0pt}\ {\isasymand}\ {\isacharparenleft}{\kern0pt}{\isasymforall}\isabound{w}{\isachardot}{\kern0pt}\ {\isasymnot}\ \isavar{gzh}\ \isavar{{\isasymrho}}\ \isavar{t}\ \isabound{w}{\isacharparenright}{\kern0pt}}%
}%
\SNIP{Hybrids-Paper-Statements:thm:gzcm-evalA+1-0}{%
\isakeywordONE{thm}\isamarkupfalse%
\ gzcm{\isacharunderscore}{\kern0pt}evalA%
\isanewline%
}%
\SNIP{Hybrids-Paper-Statements:thm:gzcm-evalA+1-1}{%
\isa{\isaconst{gzcm{\isacharunderscore}{\kern0pt}lfp}\ \isavar{mem}\ \isavar{memp}\ \isavar{mpair}\ \isavar{muni}\ \isavar{mpow}\ \isavar{mrep}\ \isavar{msep}\ \isavar{momg}\ \isavar{mch}\ \isavar{gzh}\ \isavar{gzv}\ \isavar{ClsE}\ {\isasymLongrightarrow}\ \isaconst{gzf{\isacharunderscore}{\kern0pt}evalA}\ \isavar{mem}\ \isavar{memp}\ \isavar{mpair}\ \isavar{muni}\ \isavar{mpow}\ \isavar{mrep}\ \isavar{msep}\ \isavar{momg}\ \isavar{mch}\ \isavar{gzh}\ \isavar{gzv}}%
}%
\SNIP{Hybrids-Paper-Statements:context:gzcm-cls+1-0}{%
\isakeywordONE{context}\isamarkupfalse%
\ gzcm{\isacharunderscore}{\kern0pt}cls%
}%
\SNIP{Hybrids-Paper-Statements:thm:cR-and+1-0}{%
\isakeywordONE{thm}\isamarkupfalse%
\ cR{\isacharunderscore}{\kern0pt}and%
\isanewline%
}%
\SNIP{Hybrids-Paper-Statements:thm:cR-and+1-1}{%
\isa{{\isasymlbrakk}\isaconst{gzcm{\isacharunderscore}{\kern0pt}cls}\ \isavar{mem}\ \isavar{gzv}\ \isavar{ClsS}\ \isavar{ClsR}{\isacharsemicolon}{\kern0pt}\ \isavar{ClsR}\ \isavar{R{\isadigit{1}}{\isachardot}{\kern0pt}{\isadigit{0}}}{\isacharsemicolon}{\kern0pt}\ \isavar{ClsR}\ \isavar{R{\isadigit{2}}{\isachardot}{\kern0pt}{\isadigit{0}}}{\isasymrbrakk}\ {\isasymLongrightarrow}\ \isavar{ClsR}\ {\isacharparenleft}{\kern0pt}{\isasymlambda}\isabound{x}\ \isabound{z}{\isachardot}{\kern0pt}\ \isavar{R{\isadigit{1}}{\isachardot}{\kern0pt}{\isadigit{0}}}\ \isabound{x}\ \isabound{z}\ {\isasymand}\ \isavar{R{\isadigit{2}}{\isachardot}{\kern0pt}{\isadigit{0}}}\ \isabound{x}\ \isabound{z}{\isacharparenright}{\kern0pt}}%
}%
\SNIP{Hybrids-Paper-Statements:thm:cR-eq+1-0}{%
\isakeywordONE{thm}\isamarkupfalse%
\ cR{\isacharunderscore}{\kern0pt}eq%
\isanewline%
}%
\SNIP{Hybrids-Paper-Statements:thm:cR-eq+1-1}{%
\isa{\isaconst{gzcm{\isacharunderscore}{\kern0pt}cls}\ \isavar{mem}\ \isavar{gzv}\ \isavar{ClsS}\ \isavar{ClsR}\ {\isasymLongrightarrow}\ \isavar{ClsR}\ {\isacharparenleft}{\kern0pt}{\isasymlambda}\isabound{x}\ \isabound{z}{\isachardot}{\kern0pt}\ \isabound{z}\ {\isacharequal}{\kern0pt}\ \isabound{x}{\isacharparenright}{\kern0pt}}%
}%
\SNIP{Hybrids-Paper-Statements:thm:cR-mem+1-0}{%
\isakeywordONE{thm}\isamarkupfalse%
\ cR{\isacharunderscore}{\kern0pt}mem%
\isanewline%
}%
\SNIP{Hybrids-Paper-Statements:thm:cR-mem+1-1}{%
\isa{\isaconst{gzcm{\isacharunderscore}{\kern0pt}cls}\ \isavar{mem}\ \isavar{gzv}\ \isavar{ClsS}\ \isavar{ClsR}\ {\isasymLongrightarrow}\ \isavar{ClsR}\ {\isacharparenleft}{\kern0pt}{\isasymlambda}\isabound{x}\ \isabound{z}{\isachardot}{\kern0pt}\ \isavar{mem}\ \isabound{x}\ \isavar{A}{\isacharparenright}{\kern0pt}}%
}%
\SNIP{Hybrids-Paper-Statements:thm:cR-not+1-0}{%
\isakeywordONE{thm}\isamarkupfalse%
\ cR{\isacharunderscore}{\kern0pt}not%
\isanewline%
}%
\SNIP{Hybrids-Paper-Statements:thm:cR-not+1-1}{%
\isa{{\isasymlbrakk}\isaconst{gzcm{\isacharunderscore}{\kern0pt}cls}\ \isavar{mem}\ \isavar{gzv}\ \isavar{ClsS}\ \isavar{ClsR}{\isacharsemicolon}{\kern0pt}\ \isavar{ClsR}\ \isavar{R{\isadigit{1}}{\isachardot}{\kern0pt}{\isadigit{0}}}{\isasymrbrakk}\ {\isasymLongrightarrow}\ \isavar{ClsR}\ {\isacharparenleft}{\kern0pt}{\isasymlambda}\isabound{x}\ \isabound{z}{\isachardot}{\kern0pt}\ {\isasymnot}\ \isavar{R{\isadigit{1}}{\isachardot}{\kern0pt}{\isadigit{0}}}\ \isabound{x}\ \isabound{z}{\isacharparenright}{\kern0pt}}%
}%
\SNIP{Hybrids-Paper-Statements:thm:cR-or+1-0}{%
\isakeywordONE{thm}\isamarkupfalse%
\ cR{\isacharunderscore}{\kern0pt}or%
\isanewline%
}%
\SNIP{Hybrids-Paper-Statements:thm:cR-or+1-1}{%
\isa{{\isasymlbrakk}\isaconst{gzcm{\isacharunderscore}{\kern0pt}cls}\ \isavar{mem}\ \isavar{gzv}\ \isavar{ClsS}\ \isavar{ClsR}{\isacharsemicolon}{\kern0pt}\ \isavar{ClsR}\ \isavar{P}{\isacharsemicolon}{\kern0pt}\ \isavar{ClsR}\ \isavar{Q}{\isasymrbrakk}\ {\isasymLongrightarrow}\ \isavar{ClsR}\ {\isacharparenleft}{\kern0pt}{\isasymlambda}\isabound{x}\ \isabound{z}{\isachardot}{\kern0pt}\ \isavar{P}\ \isabound{x}\ \isabound{z}\ {\isasymor}\ \isavar{Q}\ \isabound{x}\ \isabound{z}{\isacharparenright}{\kern0pt}}%
}%
\SNIP{Hybrids-Paper-Statements:thm:cR-sec0+1-0}{%
\isakeywordONE{thm}\isamarkupfalse%
\ cR{\isacharunderscore}{\kern0pt}sec{\isadigit{0}}%
\isanewline%
}%
\SNIP{Hybrids-Paper-Statements:thm:cR-sec0+1-1}{%
\isa{\isaconst{gzcm{\isacharunderscore}{\kern0pt}cls}\ \isavar{mem}\ \isavar{gzv}\ \isavar{ClsS}\ \isavar{ClsR}\ {\isasymLongrightarrow}\ \isavar{ClsR}\ {\isacharparenleft}{\kern0pt}{\isasymlambda}\isabound{x}\ \isabound{z}{\isachardot}{\kern0pt}\ \isavar{gzv}\ {\isacharparenleft}{\kern0pt}\isaconst{case{\isacharunderscore}{\kern0pt}nat}\ {\isacharparenleft}{\kern0pt}\isaconst{VS}\ \isabound{x}{\isacharparenright}{\kern0pt}\ \isavar{{\isasymrho}}{\isacharparenright}{\kern0pt}\ \isavar{t}\ {\isacharparenleft}{\kern0pt}\isaconst{VS}\ \isabound{z}{\isacharparenright}{\kern0pt}{\isacharparenright}{\kern0pt}}%
}%
\SNIP{Hybrids-Paper-Statements:thm:cS-and+1-0}{%
\isakeywordONE{thm}\isamarkupfalse%
\ cS{\isacharunderscore}{\kern0pt}and%
\isanewline%
}%
\SNIP{Hybrids-Paper-Statements:thm:cS-and+1-1}{%
\isa{{\isasymlbrakk}\isaconst{gzcm{\isacharunderscore}{\kern0pt}cls}\ \isavar{mem}\ \isavar{gzv}\ \isavar{ClsS}\ \isavar{ClsR}{\isacharsemicolon}{\kern0pt}\ \isavar{ClsS}\ \isavar{P}{\isacharsemicolon}{\kern0pt}\ \isavar{ClsS}\ \isavar{Q}{\isasymrbrakk}\ {\isasymLongrightarrow}\ \isavar{ClsS}\ {\isacharparenleft}{\kern0pt}{\isasymlambda}\isabound{x}{\isachardot}{\kern0pt}\ \isavar{P}\ \isabound{x}\ {\isasymand}\ \isavar{Q}\ \isabound{x}{\isacharparenright}{\kern0pt}}%
}%
\SNIP{Hybrids-Paper-Statements:thm:cS-mem+1-0}{%
\isakeywordONE{thm}\isamarkupfalse%
\ cS{\isacharunderscore}{\kern0pt}mem%
\isanewline%
}%
\SNIP{Hybrids-Paper-Statements:thm:cS-mem+1-1}{%
\isa{\isaconst{gzcm{\isacharunderscore}{\kern0pt}cls}\ \isavar{mem}\ \isavar{gzv}\ \isavar{ClsS}\ \isavar{ClsR}\ {\isasymLongrightarrow}\ \isavar{ClsS}\ {\isacharparenleft}{\kern0pt}{\isasymlambda}\isabound{x}{\isachardot}{\kern0pt}\ \isavar{mem}\ \isabound{x}\ \isavar{A}{\isacharparenright}{\kern0pt}}%
}%
\SNIP{Hybrids-Paper-Statements:thm:cS-sec0+1-0}{%
\isakeywordONE{thm}\isamarkupfalse%
\ cS{\isacharunderscore}{\kern0pt}sec{\isadigit{0}}%
\isanewline%
}%
\SNIP{Hybrids-Paper-Statements:thm:cS-sec0+1-1}{%
\isa{\isaconst{gzcm{\isacharunderscore}{\kern0pt}cls}\ \isavar{mem}\ \isavar{gzv}\ \isavar{ClsS}\ \isavar{ClsR}\ {\isasymLongrightarrow}\ \isavar{ClsS}\ {\isacharparenleft}{\kern0pt}{\isasymlambda}\isabound{x}{\isachardot}{\kern0pt}\ \isavar{gzv}\ {\isacharparenleft}{\kern0pt}\isaconst{case{\isacharunderscore}{\kern0pt}nat}\ {\isacharparenleft}{\kern0pt}\isaconst{VS}\ \isabound{x}{\isacharparenright}{\kern0pt}\ \isavar{{\isasymrho}}{\isacharparenright}{\kern0pt}\ \isavar{t}\ \isavar{r}{\isacharparenright}{\kern0pt}}%
}%
\SNIP{Hybrids-Paper-Statements:thm:cS-secU+1-0}{%
\isakeywordONE{thm}\isamarkupfalse%
\ cS{\isacharunderscore}{\kern0pt}secU%
\isanewline%
}%
\SNIP{Hybrids-Paper-Statements:thm:cS-secU+1-1}{%
\isa{\isaconst{gzcm{\isacharunderscore}{\kern0pt}cls}\ \isavar{mem}\ \isavar{gzv}\ \isavar{ClsS}\ \isavar{ClsR}\ {\isasymLongrightarrow}\ \isavar{ClsS}\ {\isacharparenleft}{\kern0pt}{\isasymlambda}\isabound{x}{\isachardot}{\kern0pt}\ \isavar{gzv}\ {\isacharparenleft}{\kern0pt}\isavar{{\isasymrho}}{\isacharparenleft}{\kern0pt}\isavar{k}\ {\isacharcolon}{\kern0pt}{\isacharequal}{\kern0pt}\ \isaconst{VS}\ \isabound{x}{\isacharparenright}{\kern0pt}{\isacharparenright}{\kern0pt}\ \isavar{t}\ \isavar{r}{\isacharparenright}{\kern0pt}}%
}%
\SNIP{Hybrids-Paper-Statements:context:gzcm-set+1-0}{%
\isakeywordONE{context}\isamarkupfalse%
\ gzcm{\isacharunderscore}{\kern0pt}set%
}%
\SNIP{Hybrids-Paper-Statements:thm:cl-ch+1-0}{%
\isakeywordONE{thm}\isamarkupfalse%
\ cl{\isacharunderscore}{\kern0pt}ch%
\isanewline%
}%
\SNIP{Hybrids-Paper-Statements:thm:cl-ch+1-1}{%
\isa{{\isasymlbrakk}\isaconst{gzcm{\isacharunderscore}{\kern0pt}set}\ \isavar{mem}\ \isavar{mrep}\ \isavar{msep}\ \isavar{mch}\ \isavar{ClsS}\ \isavar{ClsR}{\isacharsemicolon}{\kern0pt}\ \isavar{ClsS}\ \isavar{P}{\isacharsemicolon}{\kern0pt}\ \isavar{P}\ \isavar{x}{\isasymrbrakk}\ {\isasymLongrightarrow}\ \isavar{P}\ {\isacharparenleft}{\kern0pt}\isavar{mch}\ \isavar{P}{\isacharparenright}{\kern0pt}}%
}%
\SNIP{Hybrids-Paper-Statements:thm:cl-ind+1-0}{%
\isakeywordONE{thm}\isamarkupfalse%
\ cl{\isacharunderscore}{\kern0pt}ind%
\isanewline%
}%
\SNIP{Hybrids-Paper-Statements:thm:cl-ind+1-1}{%
\isa{{\isasymlbrakk}\isaconst{gzcm{\isacharunderscore}{\kern0pt}set}\ \isavar{mem}\ \isavar{mrep}\ \isavar{msep}\ \isavar{mch}\ \isavar{ClsS}\ \isavar{ClsR}{\isacharsemicolon}{\kern0pt}\ \isavar{ClsS}\ \isavar{P}{\isacharsemicolon}{\kern0pt}\ {\isasymAnd}\isabound{x}{\isachardot}{\kern0pt}\ {\isacharparenleft}{\kern0pt}{\isasymAnd}\isabound{y}{\isachardot}{\kern0pt}\ \isavar{mem}\ \isabound{y}\ \isabound{x}\ {\isasymLongrightarrow}\ \isavar{P}\ \isabound{y}{\isacharparenright}{\kern0pt}\ {\isasymLongrightarrow}\ \isavar{P}\ \isabound{x}{\isasymrbrakk}\ {\isasymLongrightarrow}\ \isavar{P}\ \isavar{x}}%
}%
\SNIP{Hybrids-Paper-Statements:thm:cl-rep+1-0}{%
\isakeywordONE{thm}\isamarkupfalse%
\ cl{\isacharunderscore}{\kern0pt}rep%
\isanewline%
}%
\SNIP{Hybrids-Paper-Statements:thm:cl-rep+1-1}{%
\isa{{\isasymlbrakk}\isaconst{gzcm{\isacharunderscore}{\kern0pt}set}\ \isavar{mem}\ \isavar{mrep}\ \isavar{msep}\ \isavar{mch}\ \isavar{ClsS}\ \isavar{ClsR}{\isacharsemicolon}{\kern0pt}\ \isavar{ClsR}\ {\isacharparenleft}{\kern0pt}{\isasymlambda}\isabound{x}\ \isabound{z}{\isachardot}{\kern0pt}\ \isabound{z}\ {\isacharequal}{\kern0pt}\ \isavar{F}\ \isabound{x}{\isacharparenright}{\kern0pt}{\isasymrbrakk}\ {\isasymLongrightarrow}\ \isavar{mem}\ \isavar{z}\ {\isacharparenleft}{\kern0pt}\isavar{mrep}\ \isavar{A}\ \isavar{F}{\isacharparenright}{\kern0pt}\ {\isacharequal}{\kern0pt}\ {\isacharparenleft}{\kern0pt}{\isasymexists}\isabound{u}{\isachardot}{\kern0pt}\ \isavar{mem}\ \isabound{u}\ \isavar{A}\ {\isasymand}\ \isavar{z}\ {\isacharequal}{\kern0pt}\ \isavar{F}\ \isabound{u}{\isacharparenright}{\kern0pt}}%
}%
\SNIP{Hybrids-Paper-Statements:thm:cl-sep+1-0}{%
\isakeywordONE{thm}\isamarkupfalse%
\ cl{\isacharunderscore}{\kern0pt}sep%
\isanewline%
}%
\SNIP{Hybrids-Paper-Statements:thm:cl-sep+1-1}{%
\isa{{\isasymlbrakk}\isaconst{gzcm{\isacharunderscore}{\kern0pt}set}\ \isavar{mem}\ \isavar{mrep}\ \isavar{msep}\ \isavar{mch}\ \isavar{ClsS}\ \isavar{ClsR}{\isacharsemicolon}{\kern0pt}\ \isavar{ClsS}\ \isavar{P}{\isasymrbrakk}\ {\isasymLongrightarrow}\ \isavar{mem}\ \isavar{z}\ {\isacharparenleft}{\kern0pt}\isavar{msep}\ \isavar{A}\ \isavar{P}{\isacharparenright}{\kern0pt}\ {\isacharequal}{\kern0pt}\ {\isacharparenleft}{\kern0pt}\isavar{mem}\ \isavar{z}\ \isavar{A}\ {\isasymand}\ \isavar{P}\ \isavar{z}{\isacharparenright}{\kern0pt}}%
}%
\SNIP{Hybrids-Paper-Statements:context:gzcm-model2-core+1-0}{%
\isakeywordONE{context}\isamarkupfalse%
\ gzcm{\isacharunderscore}{\kern0pt}model{\isadigit{2}}{\isacharunderscore}{\kern0pt}core%
}%
\SNIP{Hybrids-Paper-Statements:thm:cls-SepP+1-0}{%
\isakeywordONE{thm}\isamarkupfalse%
\ cls{\isacharunderscore}{\kern0pt}SepP%
\isanewline%
}%
\SNIP{Hybrids-Paper-Statements:thm:cls-SepP+1-1}{%
\isa{\isaconst{gzcm{\isacharunderscore}{\kern0pt}model{\isadigit{2}}{\isacharunderscore}{\kern0pt}core}\ \isavar{mem}\ \isavar{memp}\ \isavar{mpair}\ \isavar{muni}\ \isavar{mpow}\ \isavar{mrep}\ \isavar{msep}\ \isavar{momg}\ \isavar{mch}\ \isavar{gzh}\ \isavar{gzv}\ \isavar{ClsS}\ \isavar{ClsR}\ {\isasymLongrightarrow}\ \isavar{ClsS}\ {\isacharparenleft}{\kern0pt}\isaconst{gzf{\isacharunderscore}{\kern0pt}evalA{\isachardot}{\kern0pt}gzSepP}\ \isavar{mem}\ \isavar{gzv}\ \isavar{{\isasymrho}}\ \isavar{A}\ \isavar{f}{\isacharparenright}{\kern0pt}}%
}%
\SNIP{Hybrids-Paper-Statements:thm:gzcm-fpmodel-core+1-0}{%
\isakeywordONE{thm}\isamarkupfalse%
\ gzcm{\isacharunderscore}{\kern0pt}fpmodel{\isacharunderscore}{\kern0pt}core%
\isanewline%
}%
\SNIP{Hybrids-Paper-Statements:thm:gzcm-fpmodel-core+1-1}{%
\isa{\isaconst{gzcm{\isacharunderscore}{\kern0pt}model{\isadigit{2}}{\isacharunderscore}{\kern0pt}core}\ \isavar{mem}\ \isavar{memp}\ \isavar{mpair}\ \isavar{muni}\ \isavar{mpow}\ \isavar{mrep}\ \isavar{msep}\ \isavar{momg}\ \isavar{mch}\ \isavar{gzh}\ \isavar{gzv}\ \isavar{ClsS}\ \isavar{ClsR}\ {\isasymLongrightarrow}\ \isaconst{gz{\isacharunderscore}{\kern0pt}fpmodel{\isacharunderscore}{\kern0pt}core}\ \isavar{mem}\ \isavar{memp}\ \isavar{mpair}\ \isavar{muni}\ \isavar{mpow}\ \isavar{mrep}\ \isavar{msep}\ \isavar{momg}\ \isavar{mch}\ \isavar{gzh}\ \isavar{gzv}}%
}%
\SNIP{Hybrids-Paper-Statements:thm:gzcm-w-ch+1-0}{%
\isakeywordONE{thm}\isamarkupfalse%
\ gzcm{\isacharunderscore}{\kern0pt}w{\isacharunderscore}{\kern0pt}ch%
\isanewline%
}%
\SNIP{Hybrids-Paper-Statements:thm:gzcm-w-ch+1-1}{%
\isa{\isaconst{gzcm{\isacharunderscore}{\kern0pt}model{\isadigit{2}}{\isacharunderscore}{\kern0pt}core}\ \isavar{mem}\ \isavar{memp}\ \isavar{mpair}\ \isavar{muni}\ \isavar{mpow}\ \isavar{mrep}\ \isavar{msep}\ \isavar{momg}\ \isavar{mch}\ \isavar{gzh}\ \isavar{gzv}\ \isavar{ClsS}\ \isavar{ClsR}\ {\isasymLongrightarrow}\ \isaconst{gzw{\isacharunderscore}{\kern0pt}chA}\ \isavar{mem}\ \isavar{memp}\ \isavar{mpair}\ \isavar{muni}\ \isavar{mpow}\ \isavar{mrep}\ \isavar{msep}\ \isavar{momg}\ \isavar{mch}\ \isavar{gzh}\ \isavar{gzv}}%
}%
\SNIP{Hybrids-Paper-Statements:thm:gzcm-w-ind+1-0}{%
\isakeywordONE{thm}\isamarkupfalse%
\ gzcm{\isacharunderscore}{\kern0pt}w{\isacharunderscore}{\kern0pt}ind%
\isanewline%
}%
\SNIP{Hybrids-Paper-Statements:thm:gzcm-w-ind+1-1}{%
\isa{\isaconst{gzcm{\isacharunderscore}{\kern0pt}model{\isadigit{2}}{\isacharunderscore}{\kern0pt}core}\ \isavar{mem}\ \isavar{memp}\ \isavar{mpair}\ \isavar{muni}\ \isavar{mpow}\ \isavar{mrep}\ \isavar{msep}\ \isavar{momg}\ \isavar{mch}\ \isavar{gzh}\ \isavar{gzv}\ \isavar{ClsS}\ \isavar{ClsR}\ {\isasymLongrightarrow}\ \isaconst{gzw{\isacharunderscore}{\kern0pt}foundA}\ \isavar{mem}\ \isavar{memp}\ \isavar{mpair}\ \isavar{muni}\ \isavar{mpow}\ \isavar{mrep}\ \isavar{msep}\ \isavar{momg}\ \isavar{mch}\ \isavar{gzh}\ \isavar{gzv}}%
}%
\SNIP{Hybrids-Paper-Statements:thm:gzcm-w-ind-dec+1-0}{%
\isakeywordONE{thm}\isamarkupfalse%
\ gzcm{\isacharunderscore}{\kern0pt}w{\isacharunderscore}{\kern0pt}ind{\isacharunderscore}{\kern0pt}dec%
\isanewline%
}%
\SNIP{Hybrids-Paper-Statements:thm:gzcm-w-ind-dec+1-1}{%
\isa{\isaconst{gzcm{\isacharunderscore}{\kern0pt}model{\isadigit{2}}{\isacharunderscore}{\kern0pt}core}\ \isavar{mem}\ \isavar{memp}\ \isavar{mpair}\ \isavar{muni}\ \isavar{mpow}\ \isavar{mrep}\ \isavar{msep}\ \isavar{momg}\ \isavar{mch}\ \isavar{gzh}\ \isavar{gzv}\ \isavar{ClsS}\ \isavar{ClsR}\ {\isasymLongrightarrow}\ \isaconst{gzw{\isacharunderscore}{\kern0pt}found{\isacharunderscore}{\kern0pt}decA}\ \isavar{mem}\ \isavar{memp}\ \isavar{mpair}\ \isavar{muni}\ \isavar{mpow}\ \isavar{mrep}\ \isavar{msep}\ \isavar{momg}\ \isavar{mch}\ \isavar{gzh}\ \isavar{gzv}}%
}%
\SNIP{Hybrids-Paper-Statements:thm:gzcm-w-rep+1-0}{%
\isakeywordONE{thm}\isamarkupfalse%
\ gzcm{\isacharunderscore}{\kern0pt}w{\isacharunderscore}{\kern0pt}rep%
\isanewline%
}%
\SNIP{Hybrids-Paper-Statements:thm:gzcm-w-rep+1-1}{%
\isa{\isaconst{gzcm{\isacharunderscore}{\kern0pt}model{\isadigit{2}}{\isacharunderscore}{\kern0pt}core}\ \isavar{mem}\ \isavar{memp}\ \isavar{mpair}\ \isavar{muni}\ \isavar{mpow}\ \isavar{mrep}\ \isavar{msep}\ \isavar{momg}\ \isavar{mch}\ \isavar{gzh}\ \isavar{gzv}\ \isavar{ClsS}\ \isavar{ClsR}\ {\isasymLongrightarrow}\ \isaconst{gzw{\isacharunderscore}{\kern0pt}repA}\ \isavar{mem}\ \isavar{memp}\ \isavar{mpair}\ \isavar{muni}\ \isavar{mpow}\ \isavar{mrep}\ \isavar{msep}\ \isavar{momg}\ \isavar{mch}\ \isavar{gzh}\ \isavar{gzv}}%
}%
\SNIP{Hybrids-Paper-Statements:thm:gzcm-w-sep+1-0}{%
\isakeywordONE{thm}\isamarkupfalse%
\ gzcm{\isacharunderscore}{\kern0pt}w{\isacharunderscore}{\kern0pt}sep%
\isanewline%
}%
\SNIP{Hybrids-Paper-Statements:thm:gzcm-w-sep+1-1}{%
\isa{\isaconst{gzcm{\isacharunderscore}{\kern0pt}model{\isadigit{2}}{\isacharunderscore}{\kern0pt}core}\ \isavar{mem}\ \isavar{memp}\ \isavar{mpair}\ \isavar{muni}\ \isavar{mpow}\ \isavar{mrep}\ \isavar{msep}\ \isavar{momg}\ \isavar{mch}\ \isavar{gzh}\ \isavar{gzv}\ \isavar{ClsS}\ \isavar{ClsR}\ {\isasymLongrightarrow}\ \isaconst{gzw{\isacharunderscore}{\kern0pt}sepA}\ \isavar{mem}\ \isavar{memp}\ \isavar{mpair}\ \isavar{muni}\ \isavar{mpow}\ \isavar{mrep}\ \isavar{msep}\ \isavar{momg}\ \isavar{mch}\ \isavar{gzh}\ \isavar{gzv}}%
}%
\SNIP{Hybrids-Paper-Statements:thm:repF-graph+1-0}{%
\isakeywordONE{thm}\isamarkupfalse%
\ repF{\isacharunderscore}{\kern0pt}graph%
\isanewline%
}%
\SNIP{Hybrids-Paper-Statements:thm:repF-graph+1-1}{%
\isa{{\isasymlbrakk}\isaconst{gzcm{\isacharunderscore}{\kern0pt}model{\isadigit{2}}{\isacharunderscore}{\kern0pt}core}\ \isavar{mem}\ \isavar{memp}\ \isavar{mpair}\ \isavar{muni}\ \isavar{mpow}\ \isavar{mrep}\ \isavar{msep}\ \isavar{momg}\ \isavar{mch}\ \isavar{gzh}\ \isavar{gzv}\ \isavar{ClsS}\ \isavar{ClsR}{\isacharsemicolon}{\kern0pt}\ \isavar{gzv}\ \isavar{{\isasymrho}}\ \isavar{a}\ {\isacharparenleft}{\kern0pt}\isaconst{VS}\ \isavar{A}{\isacharparenright}{\kern0pt}{\isacharsemicolon}{\kern0pt}\ \isavar{gzv}\ \isavar{{\isasymrho}}\ {\isacharparenleft}{\kern0pt}\isaconst{gset{\isacharunderscore}{\kern0pt}ops{\isachardot}{\kern0pt}sBall}\ \isaconst{gzMem}\ \isaconst{gzAll}\ \isavar{a}\ {\isacharparenleft}{\kern0pt}\isactrlbold {\isasymlambda}\isaconst{gzS}\ {\isacharparenleft}{\kern0pt}{\isacharparenleft}{\kern0pt}{\isasymupharpoonleft}\isavar{f}{\isacharparenright}{\kern0pt}\ \isactrlbold {\isasymcdot}\ \isactrlbold v\isactrlsub {\isadigit{0}}{\isacharparenright}{\kern0pt}{\isacharparenright}{\kern0pt}{\isacharparenright}{\kern0pt}\ {\isacharparenleft}{\kern0pt}\isaconst{VN}\ {\isasymlbrace}\isaconst{True}{\isasymrbrace}{\isacharparenright}{\kern0pt}{\isasymrbrakk}\ {\isasymLongrightarrow}\ {\isacharparenleft}{\kern0pt}{\isasymlambda}\isabound{x}\ \isabound{z}{\isachardot}{\kern0pt}\ \isabound{z}\ {\isacharequal}{\kern0pt}\ \isaconst{gzf{\isacharunderscore}{\kern0pt}evalA{\isachardot}{\kern0pt}gzRepF}\ \isavar{mem}\ \isavar{gzv}\ \isavar{{\isasymrho}}\ \isavar{A}\ \isavar{f}\ \isabound{x}{\isacharparenright}{\kern0pt}\ {\isacharequal}{\kern0pt}\ \isaconst{gzcm{\isacharunderscore}{\kern0pt}model{\isadigit{2}}{\isacharunderscore}{\kern0pt}core{\isachardot}{\kern0pt}gzcmRepG}\ \isavar{mem}\ \isavar{gzv}\ \isavar{{\isasymrho}}\ \isavar{A}\ \isavar{f}}%
}%
\SNIP{Hybrids-Paper-Statements:context:crows+1-0}{%
\isakeywordONE{context}\isamarkupfalse%
\ crows%
}%
\SNIP{Hybrids-Paper-Statements:thm:crows-accept+1-0}{%
\isakeywordONE{thm}\isamarkupfalse%
\ crows{\isacharunderscore}{\kern0pt}accept%
\isanewline%
}%
\SNIP{Hybrids-Paper-Statements:thm:crows-accept+1-1}{%
\isa{{\isasymlbrakk}\isaconst{crows}\ \isavar{Rd}\ \isavar{Rr}{\isacharsemicolon}{\kern0pt}\ \isaconst{prf{\isacharunderscore}{\kern0pt}derives{\isachardot}{\kern0pt}valid}\ {\isacharparenleft}{\kern0pt}\isaconst{crows{\isachardot}{\kern0pt}crD}\ \isavar{Rr}{\isacharparenright}{\kern0pt}\ {\isacharparenleft}{\kern0pt}{\isacharparenleft}{\kern0pt}{\isasymemptyset}{\isacharcomma}{\kern0pt}\ \isavar{c}{\isacharparenright}{\kern0pt}\ {\isacharhash}{\kern0pt}\ \isavar{Q}{\isacharparenright}{\kern0pt}{\isasymrbrakk}\ {\isasymLongrightarrow}\ {\isasymemptyset}\ {\isasymturnstile}\ \isaconst{iChkD}\ {\isacharparenleft}{\kern0pt}\isaconst{crows{\isachardot}{\kern0pt}crDt}\ \isavar{Rd}{\isacharparenright}{\kern0pt}\ {\isacharparenleft}{\kern0pt}\isactrlbold n{\isasymlbrace}{\isacharparenleft}{\kern0pt}{\isasymemptyset}{\isacharcomma}{\kern0pt}\ \isavar{c}{\isacharparenright}{\kern0pt}\ {\isacharhash}{\kern0pt}\ \isavar{Q}{\isasymrbrace}{\isacharparenright}{\kern0pt}\ {\isacharparenleft}{\kern0pt}\isactrlbold n{\isasymlbrace}\isavar{c}{\isasymrbrace}{\isacharparenright}{\kern0pt}}%
}%
\SNIP{Hybrids-Paper-Statements:context:crows-exact+1-0}{%
\isakeywordONE{context}\isamarkupfalse%
\ crows{\isacharunderscore}{\kern0pt}exact%
}%
\SNIP{Hybrids-Paper-Statements:thm:cxr-accept+1-0}{%
\isakeywordONE{thm}\isamarkupfalse%
\ cxr{\isacharunderscore}{\kern0pt}accept%
\isanewline%
}%
\SNIP{Hybrids-Paper-Statements:thm:cxr-accept+1-1}{%
\isa{{\isasymlbrakk}\isaconst{crows{\isacharunderscore}{\kern0pt}exact}\ \isavar{Rd}\ \isavar{Rr}\ \isavar{Inv}{\isacharsemicolon}{\kern0pt}\ {\isasymemptyset}\ {\isasymturnstile}\ \isaconst{iChkD}\ {\isacharparenleft}{\kern0pt}\isaconst{drvChkIdxG}\ \isavar{Rd}{\isacharparenright}{\kern0pt}\ {\isacharparenleft}{\kern0pt}\isactrlbold n\isavar{L}{\isacharparenright}{\kern0pt}\ {\isacharparenleft}{\kern0pt}\isactrlbold n{\isasymlbrace}\isavar{c}{\isasymrbrace}{\isacharparenright}{\kern0pt}{\isasymrbrakk}\ {\isasymLongrightarrow}\ {\isasymexists}\isabound{P}{\isachardot}{\kern0pt}\ \isavar{L}\ {\isacharequal}{\kern0pt}\ {\isasymlbrace}\isabound{P}{\isasymrbrace}\ {\isasymand}\ \isaconst{prf{\isacharunderscore}{\kern0pt}derives{\isachardot}{\kern0pt}proves}\ {\isacharparenleft}{\kern0pt}\isaconst{cz{\isacharunderscore}{\kern0pt}DR}\ \isavar{Rr}{\isacharparenright}{\kern0pt}\ \isabound{P}\ {\isasymemptyset}\ \isavar{c}\ {\isasymand}\ {\isacharparenleft}{\kern0pt}{\isasymforall}\isabound{{\isasymDelta}}\ \isabound{d}{\isachardot}{\kern0pt}\ \isabound{P}\ {\isasymC}{\isasymlbrakk}\isabound{{\isasymDelta}}\ {\isasymturnstile}\ \isabound{d}{\isasymrbrakk}\ {\isasymlongrightarrow}\ \isavar{Inv}\ \isabound{{\isasymDelta}}\ \isabound{d}{\isacharparenright}{\kern0pt}}%
}%
\SNIP{Hybrids-Paper-Statements:context:fo-struct+3-0}{%
\isakeywordONE{context}\isamarkupfalse%
\ fo{\isacharunderscore}{\kern0pt}struct%
}%
\SNIP{Hybrids-Paper-Statements:thm:cz-SatL-E+1-0}{%
\isakeywordONE{thm}\isamarkupfalse%
\ cz{\isacharunderscore}{\kern0pt}SatL{\isacharunderscore}{\kern0pt}E%
\isanewline%
}%
\SNIP{Hybrids-Paper-Statements:thm:cz-SatL-E+1-1}{%
\isa{{\isasymlbrakk}\isaconst{fo{\isacharunderscore}{\kern0pt}struct}\ \isavar{W}\ \isavar{HS}\ \isavar{ent}\ \isavar{Dm}\ \isavar{Eq}\ \isavar{Qf}\ \isavar{Ep}\ \isavar{ehC}\ \isavar{etC}\ \isavar{E{\isadigit{0}}{\isachardot}{\kern0pt}{\isadigit{0}}}\ \isavar{Cn}\ \isavar{At}{\isacharsemicolon}{\kern0pt}\ \isavar{ent}\ \isavar{{\isasymGamma}}\ {\isacharparenleft}{\kern0pt}\isaconst{fo{\isacharunderscore}{\kern0pt}struct{\isachardot}{\kern0pt}cz{\isacharunderscore}{\kern0pt}SatL}\ \isavar{Qf}\ \isavar{Ep}\ \isavar{At}\ \isavar{l}\ \isavar{e}{\isacharparenright}{\kern0pt}{\isacharsemicolon}{\kern0pt}\ \isavar{ent}\ \isavar{{\isasymGamma}}\ {\isacharparenleft}{\kern0pt}\isavar{x}\ \isactrlbold N{\isacharparenright}{\kern0pt}{\isacharsemicolon}{\kern0pt}\ \isavar{ent}\ \isavar{{\isasymGamma}}\ {\isacharparenleft}{\kern0pt}\isaconst{rga{\isachardot}{\kern0pt}gapSub}\ {\isacharparenleft}{\kern0pt}\isactrlbold S\ \isavar{x}{\isacharparenright}{\kern0pt}\ {\isacharparenleft}{\kern0pt}\isaconst{rga{\isachardot}{\kern0pt}cmp}\ \isaconst{rga{\isachardot}{\kern0pt}length{\isacharunderscore}{\kern0pt}encIdx}\ \isactrlbold {\isasymcdot}\ \isavar{l}\ \isactrlbold {\isasymcdot}\ \isavar{l}{\isacharparenright}{\kern0pt}\ \isactrlbold {\isacharequal}{\kern0pt}\ \isactrlbold {\isadigit{0}}{\isacharparenright}{\kern0pt}{\isasymrbrakk}\ {\isasymLongrightarrow}\ \isavar{ent}\ \isavar{{\isasymGamma}}\ {\isacharparenleft}{\kern0pt}\isaconst{fo{\isacharunderscore}{\kern0pt}struct{\isachardot}{\kern0pt}zsx{\isacharunderscore}{\kern0pt}Sat}\ \isavar{Qf}\ \isavar{Ep}\ \isavar{At}\ {\isacharparenleft}{\kern0pt}\isaconst{rga{\isachardot}{\kern0pt}lstIdx}\ \isavar{l}\ \isavar{x}{\isacharparenright}{\kern0pt}\ \isavar{e}{\isacharparenright}{\kern0pt}}%
}%
\SNIP{Hybrids-Paper-Statements:thm:cz-SatL-len0+1-0}{%
\isakeywordONE{thm}\isamarkupfalse%
\ cz{\isacharunderscore}{\kern0pt}SatL{\isacharunderscore}{\kern0pt}len{\isadigit{0}}%
\isanewline%
}%
\SNIP{Hybrids-Paper-Statements:thm:cz-SatL-len0+1-1}{%
\isa{{\isasymlbrakk}\isaconst{fo{\isacharunderscore}{\kern0pt}struct}\ \isavar{W}\ \isavar{HS}\ \isavar{ent}\ \isavar{Dm}\ \isavar{Eq}\ \isavar{Qf}\ \isavar{Ep}\ \isavar{ehC}\ \isavar{etC}\ \isavar{E{\isadigit{0}}{\isachardot}{\kern0pt}{\isadigit{0}}}\ \isavar{Cn}\ \isavar{At}{\isacharsemicolon}{\kern0pt}\ \isaconst{wfcW}\ \isavar{W}\ \isavar{{\isasymGamma}}{\isacharsemicolon}{\kern0pt}\ \isaconst{wft}\ \isavar{l}{\isacharsemicolon}{\kern0pt}\ \isavar{ent}\ \isavar{{\isasymGamma}}\ {\isacharparenleft}{\kern0pt}\isavar{l}\ \isactrlbold N{\isacharparenright}{\kern0pt}{\isacharsemicolon}{\kern0pt}\ \isavar{W}\ \isavar{e}{\isacharsemicolon}{\kern0pt}\ \isavar{ent}\ \isavar{{\isasymGamma}}\ {\isacharparenleft}{\kern0pt}\isaconst{rga{\isachardot}{\kern0pt}cmp}\ \isaconst{rga{\isachardot}{\kern0pt}length{\isacharunderscore}{\kern0pt}encIdx}\ \isactrlbold {\isasymcdot}\ \isavar{l}\ \isactrlbold {\isasymcdot}\ \isavar{l}\ \isactrlbold {\isacharequal}{\kern0pt}\ \isactrlbold {\isadigit{0}}{\isacharparenright}{\kern0pt}{\isasymrbrakk}\ {\isasymLongrightarrow}\ \isavar{ent}\ \isavar{{\isasymGamma}}\ {\isacharparenleft}{\kern0pt}\isaconst{fo{\isacharunderscore}{\kern0pt}struct{\isachardot}{\kern0pt}cz{\isacharunderscore}{\kern0pt}SatL}\ \isavar{Qf}\ \isavar{Ep}\ \isavar{At}\ \isavar{l}\ \isavar{e}{\isacharparenright}{\kern0pt}}%
}%
\SNIP{Hybrids-Paper-Statements:thm:cz-SatL-mem+1-0}{%
\isakeywordONE{thm}\isamarkupfalse%
\ cz{\isacharunderscore}{\kern0pt}SatL{\isacharunderscore}{\kern0pt}mem%
\isanewline%
}%
\SNIP{Hybrids-Paper-Statements:thm:cz-SatL-mem+1-1}{%
\isa{{\isasymlbrakk}\isaconst{fo{\isacharunderscore}{\kern0pt}struct}\ \isavar{W}\ \isavar{HS}\ \isavar{ent}\ \isavar{Dm}\ \isavar{Eq}\ \isavar{Qf}\ \isavar{Ep}\ \isavar{ehC}\ \isavar{etC}\ \isavar{E{\isadigit{0}}{\isachardot}{\kern0pt}{\isadigit{0}}}\ \isavar{Cn}\ \isavar{At}{\isacharsemicolon}{\kern0pt}\ \isaconst{wfcW}\ \isavar{W}\ \isavar{{\isasymGamma}}{\isacharsemicolon}{\kern0pt}\ \isavar{ent}\ \isavar{{\isasymGamma}}\ {\isacharparenleft}{\kern0pt}\isaconst{fo{\isacharunderscore}{\kern0pt}struct{\isachardot}{\kern0pt}cz{\isacharunderscore}{\kern0pt}SatL}\ \isavar{Qf}\ \isavar{Ep}\ \isavar{At}\ \isavar{H}\ \isavar{e}{\isacharparenright}{\kern0pt}{\isacharsemicolon}{\kern0pt}\ \isavar{ent}\ \isavar{{\isasymGamma}}\ {\isacharparenleft}{\kern0pt}\isavar{H}\ \isactrlbold N{\isacharparenright}{\kern0pt}{\isacharsemicolon}{\kern0pt}\ \isavar{ent}\ \isavar{{\isasymGamma}}\ {\isacharparenleft}{\kern0pt}\isavar{y}\ \isactrlbold N{\isacharparenright}{\kern0pt}{\isacharsemicolon}{\kern0pt}\ \isaconst{wft}\ \isavar{H}{\isacharsemicolon}{\kern0pt}\ \isaconst{wft}\ \isavar{y}{\isacharsemicolon}{\kern0pt}\ \isavar{W}\ \isavar{e}{\isacharsemicolon}{\kern0pt}\ \isavar{ent}\ \isavar{{\isasymGamma}}\ {\isacharparenleft}{\kern0pt}\isaconst{rga{\isachardot}{\kern0pt}cmp}\ \isaconst{rga{\isachardot}{\kern0pt}insetHdIdx}\ \isactrlbold {\isasymcdot}\ \isaconst{rga{\isachardot}{\kern0pt}cpPair}\ {\isacharparenleft}{\kern0pt}\isactrlbold S\ \isavar{y}{\isacharparenright}{\kern0pt}\ \isavar{H}\ \isactrlbold {\isasymcdot}\ {\isacharparenleft}{\kern0pt}\isaconst{rga{\isachardot}{\kern0pt}cmp}\ \isaconst{rga{\isachardot}{\kern0pt}length{\isacharunderscore}{\kern0pt}encIdx}\ \isactrlbold {\isasymcdot}\ \isavar{H}\ \isactrlbold {\isasymcdot}\ \isavar{H}{\isacharparenright}{\kern0pt}\ \isactrlbold {\isasymnoteq}\ \isactrlbold {\isadigit{0}}{\isacharparenright}{\kern0pt}{\isasymrbrakk}\ {\isasymLongrightarrow}\ \isavar{ent}\ \isavar{{\isasymGamma}}\ {\isacharparenleft}{\kern0pt}\isaconst{fo{\isacharunderscore}{\kern0pt}struct{\isachardot}{\kern0pt}zsx{\isacharunderscore}{\kern0pt}Sat}\ \isavar{Qf}\ \isavar{Ep}\ \isavar{At}\ \isavar{y}\ \isavar{e}{\isacharparenright}{\kern0pt}}%
}%
\SNIP{Hybrids-Paper-Statements:thm:satx-iffI+1-0}{%
\isakeywordONE{thm}\isamarkupfalse%
\ satx{\isacharunderscore}{\kern0pt}iffI%
\isanewline%
}%
\SNIP{Hybrids-Paper-Statements:thm:satx-iffI+1-1}{%
\isa{{\isasymlbrakk}\isaconst{fo{\isacharunderscore}{\kern0pt}struct}\ \isavar{W}\ \isavar{HS}\ \isavar{ent}\ \isavar{Dm}\ \isavar{Eq}\ \isavar{Qf}\ \isavar{Ep}\ \isavar{ehC}\ \isavar{etC}\ \isavar{E{\isadigit{0}}{\isachardot}{\kern0pt}{\isadigit{0}}}\ \isavar{Cn}\ \isavar{At}{\isacharsemicolon}{\kern0pt}\ \isavar{ent}\ \isavar{{\isasymGamma}}\ {\isacharparenleft}{\kern0pt}\isavar{a}\ \isactrlbold B{\isacharparenright}{\kern0pt}{\isacharsemicolon}{\kern0pt}\ \isavar{ent}\ \isavar{{\isasymGamma}}\ {\isacharparenleft}{\kern0pt}\isavar{b}\ \isactrlbold B{\isacharparenright}{\kern0pt}{\isacharsemicolon}{\kern0pt}\ \isavar{ent}\ {\isacharparenleft}{\kern0pt}\isavar{a}\ {\isasymtriangleright}\ \isavar{{\isasymGamma}}{\isacharparenright}{\kern0pt}\ \isavar{b}{\isacharsemicolon}{\kern0pt}\ \isavar{ent}\ {\isacharparenleft}{\kern0pt}\isavar{b}\ {\isasymtriangleright}\ \isavar{{\isasymGamma}}{\isacharparenright}{\kern0pt}\ \isavar{a}{\isasymrbrakk}\ {\isasymLongrightarrow}\ \isavar{ent}\ \isavar{{\isasymGamma}}\ {\isacharparenleft}{\kern0pt}\isaconst{satx{\isacharunderscore}{\kern0pt}iff}\ \isavar{a}\ \isavar{b}{\isacharparenright}{\kern0pt}}%
}%
\SNIP{Hybrids-Paper-Statements:thm:zsx-Sat-cong+1-0}{%
\isakeywordONE{thm}\isamarkupfalse%
\ zsx{\isacharunderscore}{\kern0pt}Sat{\isacharunderscore}{\kern0pt}cong%
\isanewline%
}%
\SNIP{Hybrids-Paper-Statements:thm:zsx-Sat-cong+1-1}{%
\isa{{\isasymlbrakk}\isaconst{fo{\isacharunderscore}{\kern0pt}struct}\ \isavar{W}\ \isavar{HS}\ \isavar{ent}\ \isavar{Dm}\ \isavar{Eq}\ \isavar{Qf}\ \isavar{Ep}\ \isavar{ehC}\ \isavar{etC}\ \isavar{E{\isadigit{0}}{\isachardot}{\kern0pt}{\isadigit{0}}}\ \isavar{Cn}\ \isavar{At}{\isacharsemicolon}{\kern0pt}\ \isavar{ent}\ \isavar{{\isasymGamma}}\ {\isacharparenleft}{\kern0pt}\isavar{a}\ \isactrlbold {\isacharequal}{\kern0pt}\ \isavar{b}{\isacharparenright}{\kern0pt}{\isacharsemicolon}{\kern0pt}\ \isavar{W}\ \isavar{e}{\isacharsemicolon}{\kern0pt}\ \isavar{ent}\ \isavar{{\isasymGamma}}\ {\isacharparenleft}{\kern0pt}\isaconst{fo{\isacharunderscore}{\kern0pt}struct{\isachardot}{\kern0pt}zsx{\isacharunderscore}{\kern0pt}Sat}\ \isavar{Qf}\ \isavar{Ep}\ \isavar{At}\ \isavar{a}\ \isavar{e}{\isacharparenright}{\kern0pt}{\isasymrbrakk}\ {\isasymLongrightarrow}\ \isavar{ent}\ \isavar{{\isasymGamma}}\ {\isacharparenleft}{\kern0pt}\isaconst{fo{\isacharunderscore}{\kern0pt}struct{\isachardot}{\kern0pt}zsx{\isacharunderscore}{\kern0pt}Sat}\ \isavar{Qf}\ \isavar{Ep}\ \isavar{At}\ \isavar{b}\ \isavar{e}{\isacharparenright}{\kern0pt}\isasep\isanewline%
}%
\SNIP{Hybrids-Paper-Statements:thm:zsx-Sat-cong+1-2}{%
{\isasymlbrakk}\isaconst{fo{\isacharunderscore}{\kern0pt}struct}\ \isavar{W}\ \isavar{HS}\ \isavar{ent}\ \isavar{Dm}\ \isavar{Eq}\ \isavar{Qf}\ \isavar{Ep}\ \isavar{ehC}\ \isavar{etC}\ \isavar{E{\isadigit{0}}{\isachardot}{\kern0pt}{\isadigit{0}}}\ \isavar{Cn}\ \isavar{At}{\isacharsemicolon}{\kern0pt}\ \isavar{ent}\ \isavar{{\isasymGamma}}\ {\isacharparenleft}{\kern0pt}\isavar{a}\ \isactrlbold {\isacharequal}{\kern0pt}\ \isavar{b}{\isacharparenright}{\kern0pt}{\isacharsemicolon}{\kern0pt}\ \isavar{W}\ \isavar{e}{\isacharsemicolon}{\kern0pt}\ \isavar{ent}\ \isavar{{\isasymGamma}}\ {\isacharparenleft}{\kern0pt}\isactrlbold {\isasymnot}\isaconst{fo{\isacharunderscore}{\kern0pt}struct{\isachardot}{\kern0pt}zsx{\isacharunderscore}{\kern0pt}Sat}\ \isavar{Qf}\ \isavar{Ep}\ \isavar{At}\ \isavar{a}\ \isavar{e}{\isacharparenright}{\kern0pt}{\isasymrbrakk}\ {\isasymLongrightarrow}\ \isavar{ent}\ \isavar{{\isasymGamma}}\ {\isacharparenleft}{\kern0pt}\isactrlbold {\isasymnot}\isaconst{fo{\isacharunderscore}{\kern0pt}struct{\isachardot}{\kern0pt}zsx{\isacharunderscore}{\kern0pt}Sat}\ \isavar{Qf}\ \isavar{Ep}\ \isavar{At}\ \isavar{b}\ \isavar{e}{\isacharparenright}{\kern0pt}}%
}%
\SNIP{Hybrids-Paper-Statements:thm:zsx-inv-All+1-0}{%
\isakeywordONE{thm}\isamarkupfalse%
\ zsx{\isacharunderscore}{\kern0pt}inv{\isacharunderscore}{\kern0pt}All%
\isanewline%
}%
\SNIP{Hybrids-Paper-Statements:thm:zsx-inv-All+1-1}{%
\isa{{\isasymlbrakk}\isaconst{fo{\isacharunderscore}{\kern0pt}struct}\ \isavar{W}\ \isavar{HS}\ \isavar{ent}\ \isavar{Dm}\ \isavar{Eq}\ \isavar{Qf}\ \isavar{Ep}\ \isavar{ehC}\ \isavar{etC}\ \isavar{E{\isadigit{0}}{\isachardot}{\kern0pt}{\isadigit{0}}}\ \isavar{Cn}\ \isavar{At}{\isacharsemicolon}{\kern0pt}\ \isavar{ent}\ \isavar{{\isasymGamma}}\ {\isacharparenleft}{\kern0pt}\isavar{d}\ \isactrlbold N{\isacharparenright}{\kern0pt}{\isacharsemicolon}{\kern0pt}\ \isaconst{wft}\ \isavar{d}{\isacharsemicolon}{\kern0pt}\ \isavar{W}\ \isavar{e}{\isacharsemicolon}{\kern0pt}\ \isavar{ent}\ \isavar{{\isasymGamma}}\ {\isacharparenleft}{\kern0pt}\isaconst{fo{\isacharunderscore}{\kern0pt}struct{\isachardot}{\kern0pt}zsx{\isacharunderscore}{\kern0pt}Sat}\ \isavar{Qf}\ \isavar{Ep}\ \isavar{At}\ {\isacharparenleft}{\kern0pt}\isaconst{rga{\isachardot}{\kern0pt}zsx{\isacharunderscore}{\kern0pt}mkAll}\ \isavar{d}{\isacharparenright}{\kern0pt}\ \isavar{e}{\isacharparenright}{\kern0pt}{\isacharsemicolon}{\kern0pt}\ \isavar{ent}\ \isavar{{\isasymGamma}}\ {\isacharparenleft}{\kern0pt}\isavar{Dm}\ \isavar{x}{\isacharparenright}{\kern0pt}{\isasymrbrakk}\ {\isasymLongrightarrow}\ \isavar{ent}\ \isavar{{\isasymGamma}}\ {\isacharparenleft}{\kern0pt}\isaconst{fo{\isacharunderscore}{\kern0pt}struct{\isachardot}{\kern0pt}zsx{\isacharunderscore}{\kern0pt}Sat}\ \isavar{Qf}\ \isavar{Ep}\ \isavar{At}\ \isavar{d}\ {\isacharparenleft}{\kern0pt}\isavar{Ep}\ \isavar{x}\ \isavar{e}{\isacharparenright}{\kern0pt}{\isacharparenright}{\kern0pt}\isasep\isanewline%
}%
\SNIP{Hybrids-Paper-Statements:thm:zsx-inv-All+1-2}{%
{\isasymlbrakk}\isaconst{fo{\isacharunderscore}{\kern0pt}struct}\ \isavar{W}\ \isavar{HS}\ \isavar{ent}\ \isavar{Dm}\ \isavar{Eq}\ \isavar{Qf}\ \isavar{Ep}\ \isavar{ehC}\ \isavar{etC}\ \isavar{E{\isadigit{0}}{\isachardot}{\kern0pt}{\isadigit{0}}}\ \isavar{Cn}\ \isavar{At}{\isacharsemicolon}{\kern0pt}\ \isavar{ent}\ \isavar{{\isasymGamma}}\ {\isacharparenleft}{\kern0pt}\isavar{d}\ \isactrlbold N{\isacharparenright}{\kern0pt}{\isacharsemicolon}{\kern0pt}\ \isaconst{wft}\ \isavar{d}{\isacharsemicolon}{\kern0pt}\ \isavar{W}\ \isavar{e}{\isacharsemicolon}{\kern0pt}\ \isaconst{wfcW}\ \isavar{W}\ \isavar{{\isasymGamma}}{\isacharsemicolon}{\kern0pt}\ {\isasymAnd}\isabound{{\isasymDelta}}\ \isabound{x}{\isachardot}{\kern0pt}\ {\isasymlbrakk}\isaconst{wfcW}\ \isavar{W}\ \isabound{{\isasymDelta}}{\isacharsemicolon}{\kern0pt}\ {\isasymAnd}\isabound{{\isasymphi}}{\isachardot}{\kern0pt}\ \isavar{ent}\ \isavar{{\isasymGamma}}\ \isabound{{\isasymphi}}\ {\isasymLongrightarrow}\ \isavar{ent}\ \isabound{{\isasymDelta}}\ \isabound{{\isasymphi}}{\isacharsemicolon}{\kern0pt}\ \isavar{ent}\ \isabound{{\isasymDelta}}\ {\isacharparenleft}{\kern0pt}\isavar{Dm}\ \isabound{x}{\isacharparenright}{\kern0pt}{\isasymrbrakk}\ {\isasymLongrightarrow}\ \isavar{ent}\ \isabound{{\isasymDelta}}\ {\isacharparenleft}{\kern0pt}\isaconst{fo{\isacharunderscore}{\kern0pt}struct{\isachardot}{\kern0pt}zsx{\isacharunderscore}{\kern0pt}Sat}\ \isavar{Qf}\ \isavar{Ep}\ \isavar{At}\ \isavar{d}\ {\isacharparenleft}{\kern0pt}\isavar{Ep}\ \isabound{x}\ \isavar{e}{\isacharparenright}{\kern0pt}{\isacharparenright}{\kern0pt}{\isasymrbrakk}\ {\isasymLongrightarrow}\ \isavar{ent}\ \isavar{{\isasymGamma}}\ {\isacharparenleft}{\kern0pt}\isaconst{fo{\isacharunderscore}{\kern0pt}struct{\isachardot}{\kern0pt}zsx{\isacharunderscore}{\kern0pt}Sat}\ \isavar{Qf}\ \isavar{Ep}\ \isavar{At}\ {\isacharparenleft}{\kern0pt}\isaconst{rga{\isachardot}{\kern0pt}zsx{\isacharunderscore}{\kern0pt}mkAll}\ \isavar{d}{\isacharparenright}{\kern0pt}\ \isavar{e}{\isacharparenright}{\kern0pt}\isasep\isanewline%
}%
\SNIP{Hybrids-Paper-Statements:thm:zsx-inv-All+1-3}{%
{\isasymlbrakk}\isaconst{fo{\isacharunderscore}{\kern0pt}struct}\ \isavar{W}\ \isavar{HS}\ \isavar{ent}\ \isavar{Dm}\ \isavar{Eq}\ \isavar{Qf}\ \isavar{Ep}\ \isavar{ehC}\ \isavar{etC}\ \isavar{E{\isadigit{0}}{\isachardot}{\kern0pt}{\isadigit{0}}}\ \isavar{Cn}\ \isavar{At}{\isacharsemicolon}{\kern0pt}\ \isavar{ent}\ \isavar{{\isasymGamma}}\ {\isacharparenleft}{\kern0pt}\isavar{d}\ \isactrlbold N{\isacharparenright}{\kern0pt}{\isacharsemicolon}{\kern0pt}\ \isaconst{wft}\ \isavar{d}{\isacharsemicolon}{\kern0pt}\ \isavar{W}\ \isavar{e}{\isacharsemicolon}{\kern0pt}\ \isavar{ent}\ \isavar{{\isasymGamma}}\ {\isacharparenleft}{\kern0pt}\isactrlbold {\isasymnot}\isaconst{fo{\isacharunderscore}{\kern0pt}struct{\isachardot}{\kern0pt}zsx{\isacharunderscore}{\kern0pt}Sat}\ \isavar{Qf}\ \isavar{Ep}\ \isavar{At}\ {\isacharparenleft}{\kern0pt}\isaconst{rga{\isachardot}{\kern0pt}zsx{\isacharunderscore}{\kern0pt}mkAll}\ \isavar{d}{\isacharparenright}{\kern0pt}\ \isavar{e}{\isacharparenright}{\kern0pt}{\isacharsemicolon}{\kern0pt}\ \isaconst{wfcW}\ \isavar{W}\ \isavar{{\isasymGamma}}{\isacharsemicolon}{\kern0pt}\ {\isasymAnd}\isabound{{\isasymDelta}}\ \isabound{x}{\isachardot}{\kern0pt}\ {\isasymlbrakk}\isaconst{wfcW}\ \isavar{W}\ \isabound{{\isasymDelta}}{\isacharsemicolon}{\kern0pt}\ {\isasymAnd}\isabound{{\isasymphi}}{\isachardot}{\kern0pt}\ \isavar{ent}\ \isavar{{\isasymGamma}}\ \isabound{{\isasymphi}}\ {\isasymLongrightarrow}\ \isavar{ent}\ \isabound{{\isasymDelta}}\ \isabound{{\isasymphi}}{\isacharsemicolon}{\kern0pt}\ \isavar{ent}\ \isabound{{\isasymDelta}}\ {\isacharparenleft}{\kern0pt}\isavar{Dm}\ \isabound{x}{\isacharparenright}{\kern0pt}{\isacharsemicolon}{\kern0pt}\ \isavar{ent}\ \isabound{{\isasymDelta}}\ {\isacharparenleft}{\kern0pt}\isactrlbold {\isasymnot}\isaconst{fo{\isacharunderscore}{\kern0pt}struct{\isachardot}{\kern0pt}zsx{\isacharunderscore}{\kern0pt}Sat}\ \isavar{Qf}\ \isavar{Ep}\ \isavar{At}\ \isavar{d}\ {\isacharparenleft}{\kern0pt}\isavar{Ep}\ \isabound{x}\ \isavar{e}{\isacharparenright}{\kern0pt}{\isacharparenright}{\kern0pt}{\isasymrbrakk}\ {\isasymLongrightarrow}\ \isavar{ent}\ \isabound{{\isasymDelta}}\ \isavar{q}{\isasymrbrakk}\ {\isasymLongrightarrow}\ \isavar{ent}\ \isavar{{\isasymGamma}}\ \isavar{q}\isasep\isanewline%
}%
\SNIP{Hybrids-Paper-Statements:thm:zsx-inv-All+1-4}{%
{\isasymlbrakk}\isaconst{fo{\isacharunderscore}{\kern0pt}struct}\ \isavar{W}\ \isavar{HS}\ \isavar{ent}\ \isavar{Dm}\ \isavar{Eq}\ \isavar{Qf}\ \isavar{Ep}\ \isavar{ehC}\ \isavar{etC}\ \isavar{E{\isadigit{0}}{\isachardot}{\kern0pt}{\isadigit{0}}}\ \isavar{Cn}\ \isavar{At}{\isacharsemicolon}{\kern0pt}\ \isavar{ent}\ \isavar{{\isasymGamma}}\ {\isacharparenleft}{\kern0pt}\isavar{d}\ \isactrlbold N{\isacharparenright}{\kern0pt}{\isacharsemicolon}{\kern0pt}\ \isaconst{wft}\ \isavar{d}{\isacharsemicolon}{\kern0pt}\ \isavar{W}\ \isavar{e}{\isacharsemicolon}{\kern0pt}\ \isavar{ent}\ \isavar{{\isasymGamma}}\ {\isacharparenleft}{\kern0pt}\isactrlbold {\isasymnot}\isaconst{fo{\isacharunderscore}{\kern0pt}struct{\isachardot}{\kern0pt}zsx{\isacharunderscore}{\kern0pt}Sat}\ \isavar{Qf}\ \isavar{Ep}\ \isavar{At}\ \isavar{d}\ {\isacharparenleft}{\kern0pt}\isavar{Ep}\ \isavar{x}\ \isavar{e}{\isacharparenright}{\kern0pt}{\isacharparenright}{\kern0pt}{\isacharsemicolon}{\kern0pt}\ \isavar{ent}\ \isavar{{\isasymGamma}}\ {\isacharparenleft}{\kern0pt}\isavar{Dm}\ \isavar{x}{\isacharparenright}{\kern0pt}{\isasymrbrakk}\ {\isasymLongrightarrow}\ \isavar{ent}\ \isavar{{\isasymGamma}}\ {\isacharparenleft}{\kern0pt}\isactrlbold {\isasymnot}\isaconst{fo{\isacharunderscore}{\kern0pt}struct{\isachardot}{\kern0pt}zsx{\isacharunderscore}{\kern0pt}Sat}\ \isavar{Qf}\ \isavar{Ep}\ \isavar{At}\ {\isacharparenleft}{\kern0pt}\isaconst{rga{\isachardot}{\kern0pt}zsx{\isacharunderscore}{\kern0pt}mkAll}\ \isavar{d}{\isacharparenright}{\kern0pt}\ \isavar{e}{\isacharparenright}{\kern0pt}}%
}%
\SNIP{Hybrids-Paper-Statements:thm:zsx-inv-Eq+1-0}{%
\isakeywordONE{thm}\isamarkupfalse%
\ zsx{\isacharunderscore}{\kern0pt}inv{\isacharunderscore}{\kern0pt}Eq%
\isanewline%
}%
\SNIP{Hybrids-Paper-Statements:thm:zsx-inv-Eq+1-1}{%
\isa{{\isasymlbrakk}\isaconst{fo{\isacharunderscore}{\kern0pt}struct}\ \isavar{W}\ \isavar{HS}\ \isavar{ent}\ \isavar{Dm}\ \isavar{Eq}\ \isavar{Qf}\ \isavar{Ep}\ \isavar{ehC}\ \isavar{etC}\ \isavar{E{\isadigit{0}}{\isachardot}{\kern0pt}{\isadigit{0}}}\ \isavar{Cn}\ \isavar{At}{\isacharsemicolon}{\kern0pt}\ \isavar{ent}\ \isavar{{\isasymGamma}}\ {\isacharparenleft}{\kern0pt}\isavar{i}\ \isactrlbold N{\isacharparenright}{\kern0pt}{\isacharsemicolon}{\kern0pt}\ \isavar{ent}\ \isavar{{\isasymGamma}}\ {\isacharparenleft}{\kern0pt}\isavar{j}\ \isactrlbold N{\isacharparenright}{\kern0pt}{\isacharsemicolon}{\kern0pt}\ \isaconst{wft}\ \isavar{i}{\isacharsemicolon}{\kern0pt}\ \isaconst{wft}\ \isavar{j}{\isacharsemicolon}{\kern0pt}\ \isavar{W}\ \isavar{e}{\isacharsemicolon}{\kern0pt}\ \isavar{ent}\ \isavar{{\isasymGamma}}\ {\isacharparenleft}{\kern0pt}\isaconst{fo{\isacharunderscore}{\kern0pt}struct{\isachardot}{\kern0pt}zsx{\isacharunderscore}{\kern0pt}Sat}\ \isavar{Qf}\ \isavar{Ep}\ \isavar{At}\ {\isacharparenleft}{\kern0pt}\isaconst{rga{\isachardot}{\kern0pt}mkEqS}\ {\isacharparenleft}{\kern0pt}\isaconst{rga{\isachardot}{\kern0pt}zsx{\isacharunderscore}{\kern0pt}vc}\ \isavar{i}{\isacharparenright}{\kern0pt}\ {\isacharparenleft}{\kern0pt}\isaconst{rga{\isachardot}{\kern0pt}zsx{\isacharunderscore}{\kern0pt}vc}\ \isavar{j}{\isacharparenright}{\kern0pt}{\isacharparenright}{\kern0pt}\ \isavar{e}{\isacharparenright}{\kern0pt}{\isasymrbrakk}\ {\isasymLongrightarrow}\ \isavar{ent}\ \isavar{{\isasymGamma}}\ {\isacharparenleft}{\kern0pt}\isavar{At}\ {\isacharparenleft}{\kern0pt}\isaconst{rga{\isachardot}{\kern0pt}mkEqS}\ {\isacharparenleft}{\kern0pt}\isaconst{rga{\isachardot}{\kern0pt}zsx{\isacharunderscore}{\kern0pt}vc}\ \isavar{i}{\isacharparenright}{\kern0pt}\ {\isacharparenleft}{\kern0pt}\isaconst{rga{\isachardot}{\kern0pt}zsx{\isacharunderscore}{\kern0pt}vc}\ \isavar{j}{\isacharparenright}{\kern0pt}{\isacharparenright}{\kern0pt}\ \isavar{e}{\isacharparenright}{\kern0pt}\isasep\isanewline%
}%
\SNIP{Hybrids-Paper-Statements:thm:zsx-inv-Eq+1-2}{%
{\isasymlbrakk}\isaconst{fo{\isacharunderscore}{\kern0pt}struct}\ \isavar{W}\ \isavar{HS}\ \isavar{ent}\ \isavar{Dm}\ \isavar{Eq}\ \isavar{Qf}\ \isavar{Ep}\ \isavar{ehC}\ \isavar{etC}\ \isavar{E{\isadigit{0}}{\isachardot}{\kern0pt}{\isadigit{0}}}\ \isavar{Cn}\ \isavar{At}{\isacharsemicolon}{\kern0pt}\ \isavar{ent}\ \isavar{{\isasymGamma}}\ {\isacharparenleft}{\kern0pt}\isavar{i}\ \isactrlbold N{\isacharparenright}{\kern0pt}{\isacharsemicolon}{\kern0pt}\ \isavar{ent}\ \isavar{{\isasymGamma}}\ {\isacharparenleft}{\kern0pt}\isavar{j}\ \isactrlbold N{\isacharparenright}{\kern0pt}{\isacharsemicolon}{\kern0pt}\ \isaconst{wft}\ \isavar{i}{\isacharsemicolon}{\kern0pt}\ \isaconst{wft}\ \isavar{j}{\isacharsemicolon}{\kern0pt}\ \isavar{W}\ \isavar{e}{\isacharsemicolon}{\kern0pt}\ \isavar{ent}\ \isavar{{\isasymGamma}}\ {\isacharparenleft}{\kern0pt}\isavar{At}\ {\isacharparenleft}{\kern0pt}\isaconst{rga{\isachardot}{\kern0pt}mkEqS}\ {\isacharparenleft}{\kern0pt}\isaconst{rga{\isachardot}{\kern0pt}zsx{\isacharunderscore}{\kern0pt}vc}\ \isavar{i}{\isacharparenright}{\kern0pt}\ {\isacharparenleft}{\kern0pt}\isaconst{rga{\isachardot}{\kern0pt}zsx{\isacharunderscore}{\kern0pt}vc}\ \isavar{j}{\isacharparenright}{\kern0pt}{\isacharparenright}{\kern0pt}\ \isavar{e}{\isacharparenright}{\kern0pt}{\isasymrbrakk}\ {\isasymLongrightarrow}\ \isavar{ent}\ \isavar{{\isasymGamma}}\ {\isacharparenleft}{\kern0pt}\isaconst{fo{\isacharunderscore}{\kern0pt}struct{\isachardot}{\kern0pt}zsx{\isacharunderscore}{\kern0pt}Sat}\ \isavar{Qf}\ \isavar{Ep}\ \isavar{At}\ {\isacharparenleft}{\kern0pt}\isaconst{rga{\isachardot}{\kern0pt}mkEqS}\ {\isacharparenleft}{\kern0pt}\isaconst{rga{\isachardot}{\kern0pt}zsx{\isacharunderscore}{\kern0pt}vc}\ \isavar{i}{\isacharparenright}{\kern0pt}\ {\isacharparenleft}{\kern0pt}\isaconst{rga{\isachardot}{\kern0pt}zsx{\isacharunderscore}{\kern0pt}vc}\ \isavar{j}{\isacharparenright}{\kern0pt}{\isacharparenright}{\kern0pt}\ \isavar{e}{\isacharparenright}{\kern0pt}\isasep\isanewline%
}%
\SNIP{Hybrids-Paper-Statements:thm:zsx-inv-Eq+1-3}{%
{\isasymlbrakk}\isaconst{fo{\isacharunderscore}{\kern0pt}struct}\ \isavar{W}\ \isavar{HS}\ \isavar{ent}\ \isavar{Dm}\ \isavar{Eq}\ \isavar{Qf}\ \isavar{Ep}\ \isavar{ehC}\ \isavar{etC}\ \isavar{E{\isadigit{0}}{\isachardot}{\kern0pt}{\isadigit{0}}}\ \isavar{Cn}\ \isavar{At}{\isacharsemicolon}{\kern0pt}\ \isavar{ent}\ \isavar{{\isasymGamma}}\ {\isacharparenleft}{\kern0pt}\isavar{i}\ \isactrlbold N{\isacharparenright}{\kern0pt}{\isacharsemicolon}{\kern0pt}\ \isavar{ent}\ \isavar{{\isasymGamma}}\ {\isacharparenleft}{\kern0pt}\isavar{j}\ \isactrlbold N{\isacharparenright}{\kern0pt}{\isacharsemicolon}{\kern0pt}\ \isaconst{wft}\ \isavar{i}{\isacharsemicolon}{\kern0pt}\ \isaconst{wft}\ \isavar{j}{\isacharsemicolon}{\kern0pt}\ \isavar{W}\ \isavar{e}{\isacharsemicolon}{\kern0pt}\ \isavar{ent}\ \isavar{{\isasymGamma}}\ {\isacharparenleft}{\kern0pt}\isactrlbold {\isasymnot}\isaconst{fo{\isacharunderscore}{\kern0pt}struct{\isachardot}{\kern0pt}zsx{\isacharunderscore}{\kern0pt}Sat}\ \isavar{Qf}\ \isavar{Ep}\ \isavar{At}\ {\isacharparenleft}{\kern0pt}\isaconst{rga{\isachardot}{\kern0pt}mkEqS}\ {\isacharparenleft}{\kern0pt}\isaconst{rga{\isachardot}{\kern0pt}zsx{\isacharunderscore}{\kern0pt}vc}\ \isavar{i}{\isacharparenright}{\kern0pt}\ {\isacharparenleft}{\kern0pt}\isaconst{rga{\isachardot}{\kern0pt}zsx{\isacharunderscore}{\kern0pt}vc}\ \isavar{j}{\isacharparenright}{\kern0pt}{\isacharparenright}{\kern0pt}\ \isavar{e}{\isacharparenright}{\kern0pt}{\isasymrbrakk}\ {\isasymLongrightarrow}\ \isavar{ent}\ \isavar{{\isasymGamma}}\ {\isacharparenleft}{\kern0pt}\isactrlbold {\isasymnot}\isavar{At}\ {\isacharparenleft}{\kern0pt}\isaconst{rga{\isachardot}{\kern0pt}mkEqS}\ {\isacharparenleft}{\kern0pt}\isaconst{rga{\isachardot}{\kern0pt}zsx{\isacharunderscore}{\kern0pt}vc}\ \isavar{i}{\isacharparenright}{\kern0pt}\ {\isacharparenleft}{\kern0pt}\isaconst{rga{\isachardot}{\kern0pt}zsx{\isacharunderscore}{\kern0pt}vc}\ \isavar{j}{\isacharparenright}{\kern0pt}{\isacharparenright}{\kern0pt}\ \isavar{e}{\isacharparenright}{\kern0pt}\isasep\isanewline%
}%
\SNIP{Hybrids-Paper-Statements:thm:zsx-inv-Eq+1-4}{%
{\isasymlbrakk}\isaconst{fo{\isacharunderscore}{\kern0pt}struct}\ \isavar{W}\ \isavar{HS}\ \isavar{ent}\ \isavar{Dm}\ \isavar{Eq}\ \isavar{Qf}\ \isavar{Ep}\ \isavar{ehC}\ \isavar{etC}\ \isavar{E{\isadigit{0}}{\isachardot}{\kern0pt}{\isadigit{0}}}\ \isavar{Cn}\ \isavar{At}{\isacharsemicolon}{\kern0pt}\ \isavar{ent}\ \isavar{{\isasymGamma}}\ {\isacharparenleft}{\kern0pt}\isavar{i}\ \isactrlbold N{\isacharparenright}{\kern0pt}{\isacharsemicolon}{\kern0pt}\ \isavar{ent}\ \isavar{{\isasymGamma}}\ {\isacharparenleft}{\kern0pt}\isavar{j}\ \isactrlbold N{\isacharparenright}{\kern0pt}{\isacharsemicolon}{\kern0pt}\ \isaconst{wft}\ \isavar{i}{\isacharsemicolon}{\kern0pt}\ \isaconst{wft}\ \isavar{j}{\isacharsemicolon}{\kern0pt}\ \isavar{W}\ \isavar{e}{\isacharsemicolon}{\kern0pt}\ \isavar{ent}\ \isavar{{\isasymGamma}}\ {\isacharparenleft}{\kern0pt}\isactrlbold {\isasymnot}\isavar{At}\ {\isacharparenleft}{\kern0pt}\isaconst{rga{\isachardot}{\kern0pt}mkEqS}\ {\isacharparenleft}{\kern0pt}\isaconst{rga{\isachardot}{\kern0pt}zsx{\isacharunderscore}{\kern0pt}vc}\ \isavar{i}{\isacharparenright}{\kern0pt}\ {\isacharparenleft}{\kern0pt}\isaconst{rga{\isachardot}{\kern0pt}zsx{\isacharunderscore}{\kern0pt}vc}\ \isavar{j}{\isacharparenright}{\kern0pt}{\isacharparenright}{\kern0pt}\ \isavar{e}{\isacharparenright}{\kern0pt}{\isasymrbrakk}\ {\isasymLongrightarrow}\ \isavar{ent}\ \isavar{{\isasymGamma}}\ {\isacharparenleft}{\kern0pt}\isactrlbold {\isasymnot}\isaconst{fo{\isacharunderscore}{\kern0pt}struct{\isachardot}{\kern0pt}zsx{\isacharunderscore}{\kern0pt}Sat}\ \isavar{Qf}\ \isavar{Ep}\ \isavar{At}\ {\isacharparenleft}{\kern0pt}\isaconst{rga{\isachardot}{\kern0pt}mkEqS}\ {\isacharparenleft}{\kern0pt}\isaconst{rga{\isachardot}{\kern0pt}zsx{\isacharunderscore}{\kern0pt}vc}\ \isavar{i}{\isacharparenright}{\kern0pt}\ {\isacharparenleft}{\kern0pt}\isaconst{rga{\isachardot}{\kern0pt}zsx{\isacharunderscore}{\kern0pt}vc}\ \isavar{j}{\isacharparenright}{\kern0pt}{\isacharparenright}{\kern0pt}\ \isavar{e}{\isacharparenright}{\kern0pt}}%
}%
\SNIP{Hybrids-Paper-Statements:thm:zsx-inv-In+1-0}{%
\isakeywordONE{thm}\isamarkupfalse%
\ zsx{\isacharunderscore}{\kern0pt}inv{\isacharunderscore}{\kern0pt}In%
\isanewline%
}%
\SNIP{Hybrids-Paper-Statements:thm:zsx-inv-In+1-1}{%
\isa{{\isasymlbrakk}\isaconst{fo{\isacharunderscore}{\kern0pt}struct}\ \isavar{W}\ \isavar{HS}\ \isavar{ent}\ \isavar{Dm}\ \isavar{Eq}\ \isavar{Qf}\ \isavar{Ep}\ \isavar{ehC}\ \isavar{etC}\ \isavar{E{\isadigit{0}}{\isachardot}{\kern0pt}{\isadigit{0}}}\ \isavar{Cn}\ \isavar{At}{\isacharsemicolon}{\kern0pt}\ \isavar{ent}\ \isavar{{\isasymGamma}}\ {\isacharparenleft}{\kern0pt}\isavar{i}\ \isactrlbold N{\isacharparenright}{\kern0pt}{\isacharsemicolon}{\kern0pt}\ \isavar{ent}\ \isavar{{\isasymGamma}}\ {\isacharparenleft}{\kern0pt}\isavar{j}\ \isactrlbold N{\isacharparenright}{\kern0pt}{\isacharsemicolon}{\kern0pt}\ \isaconst{wft}\ \isavar{i}{\isacharsemicolon}{\kern0pt}\ \isaconst{wft}\ \isavar{j}{\isacharsemicolon}{\kern0pt}\ \isavar{W}\ \isavar{e}{\isacharsemicolon}{\kern0pt}\ \isavar{ent}\ \isavar{{\isasymGamma}}\ {\isacharparenleft}{\kern0pt}\isaconst{fo{\isacharunderscore}{\kern0pt}struct{\isachardot}{\kern0pt}zsx{\isacharunderscore}{\kern0pt}Sat}\ \isavar{Qf}\ \isavar{Ep}\ \isavar{At}\ {\isacharparenleft}{\kern0pt}\isaconst{rga{\isachardot}{\kern0pt}zsx{\isacharunderscore}{\kern0pt}mkIn}\ {\isacharparenleft}{\kern0pt}\isaconst{rga{\isachardot}{\kern0pt}zsx{\isacharunderscore}{\kern0pt}vc}\ \isavar{i}{\isacharparenright}{\kern0pt}\ {\isacharparenleft}{\kern0pt}\isaconst{rga{\isachardot}{\kern0pt}zsx{\isacharunderscore}{\kern0pt}vc}\ \isavar{j}{\isacharparenright}{\kern0pt}{\isacharparenright}{\kern0pt}\ \isavar{e}{\isacharparenright}{\kern0pt}{\isasymrbrakk}\ {\isasymLongrightarrow}\ \isavar{ent}\ \isavar{{\isasymGamma}}\ {\isacharparenleft}{\kern0pt}\isavar{At}\ {\isacharparenleft}{\kern0pt}\isaconst{rga{\isachardot}{\kern0pt}zsx{\isacharunderscore}{\kern0pt}mkIn}\ {\isacharparenleft}{\kern0pt}\isaconst{rga{\isachardot}{\kern0pt}zsx{\isacharunderscore}{\kern0pt}vc}\ \isavar{i}{\isacharparenright}{\kern0pt}\ {\isacharparenleft}{\kern0pt}\isaconst{rga{\isachardot}{\kern0pt}zsx{\isacharunderscore}{\kern0pt}vc}\ \isavar{j}{\isacharparenright}{\kern0pt}{\isacharparenright}{\kern0pt}\ \isavar{e}{\isacharparenright}{\kern0pt}\isasep\isanewline%
}%
\SNIP{Hybrids-Paper-Statements:thm:zsx-inv-In+1-2}{%
{\isasymlbrakk}\isaconst{fo{\isacharunderscore}{\kern0pt}struct}\ \isavar{W}\ \isavar{HS}\ \isavar{ent}\ \isavar{Dm}\ \isavar{Eq}\ \isavar{Qf}\ \isavar{Ep}\ \isavar{ehC}\ \isavar{etC}\ \isavar{E{\isadigit{0}}{\isachardot}{\kern0pt}{\isadigit{0}}}\ \isavar{Cn}\ \isavar{At}{\isacharsemicolon}{\kern0pt}\ \isavar{ent}\ \isavar{{\isasymGamma}}\ {\isacharparenleft}{\kern0pt}\isavar{i}\ \isactrlbold N{\isacharparenright}{\kern0pt}{\isacharsemicolon}{\kern0pt}\ \isavar{ent}\ \isavar{{\isasymGamma}}\ {\isacharparenleft}{\kern0pt}\isavar{j}\ \isactrlbold N{\isacharparenright}{\kern0pt}{\isacharsemicolon}{\kern0pt}\ \isaconst{wft}\ \isavar{i}{\isacharsemicolon}{\kern0pt}\ \isaconst{wft}\ \isavar{j}{\isacharsemicolon}{\kern0pt}\ \isavar{W}\ \isavar{e}{\isacharsemicolon}{\kern0pt}\ \isavar{ent}\ \isavar{{\isasymGamma}}\ {\isacharparenleft}{\kern0pt}\isavar{At}\ {\isacharparenleft}{\kern0pt}\isaconst{rga{\isachardot}{\kern0pt}zsx{\isacharunderscore}{\kern0pt}mkIn}\ {\isacharparenleft}{\kern0pt}\isaconst{rga{\isachardot}{\kern0pt}zsx{\isacharunderscore}{\kern0pt}vc}\ \isavar{i}{\isacharparenright}{\kern0pt}\ {\isacharparenleft}{\kern0pt}\isaconst{rga{\isachardot}{\kern0pt}zsx{\isacharunderscore}{\kern0pt}vc}\ \isavar{j}{\isacharparenright}{\kern0pt}{\isacharparenright}{\kern0pt}\ \isavar{e}{\isacharparenright}{\kern0pt}{\isasymrbrakk}\ {\isasymLongrightarrow}\ \isavar{ent}\ \isavar{{\isasymGamma}}\ {\isacharparenleft}{\kern0pt}\isaconst{fo{\isacharunderscore}{\kern0pt}struct{\isachardot}{\kern0pt}zsx{\isacharunderscore}{\kern0pt}Sat}\ \isavar{Qf}\ \isavar{Ep}\ \isavar{At}\ {\isacharparenleft}{\kern0pt}\isaconst{rga{\isachardot}{\kern0pt}zsx{\isacharunderscore}{\kern0pt}mkIn}\ {\isacharparenleft}{\kern0pt}\isaconst{rga{\isachardot}{\kern0pt}zsx{\isacharunderscore}{\kern0pt}vc}\ \isavar{i}{\isacharparenright}{\kern0pt}\ {\isacharparenleft}{\kern0pt}\isaconst{rga{\isachardot}{\kern0pt}zsx{\isacharunderscore}{\kern0pt}vc}\ \isavar{j}{\isacharparenright}{\kern0pt}{\isacharparenright}{\kern0pt}\ \isavar{e}{\isacharparenright}{\kern0pt}\isasep\isanewline%
}%
\SNIP{Hybrids-Paper-Statements:thm:zsx-inv-In+1-3}{%
{\isasymlbrakk}\isaconst{fo{\isacharunderscore}{\kern0pt}struct}\ \isavar{W}\ \isavar{HS}\ \isavar{ent}\ \isavar{Dm}\ \isavar{Eq}\ \isavar{Qf}\ \isavar{Ep}\ \isavar{ehC}\ \isavar{etC}\ \isavar{E{\isadigit{0}}{\isachardot}{\kern0pt}{\isadigit{0}}}\ \isavar{Cn}\ \isavar{At}{\isacharsemicolon}{\kern0pt}\ \isavar{ent}\ \isavar{{\isasymGamma}}\ {\isacharparenleft}{\kern0pt}\isavar{i}\ \isactrlbold N{\isacharparenright}{\kern0pt}{\isacharsemicolon}{\kern0pt}\ \isavar{ent}\ \isavar{{\isasymGamma}}\ {\isacharparenleft}{\kern0pt}\isavar{j}\ \isactrlbold N{\isacharparenright}{\kern0pt}{\isacharsemicolon}{\kern0pt}\ \isaconst{wft}\ \isavar{i}{\isacharsemicolon}{\kern0pt}\ \isaconst{wft}\ \isavar{j}{\isacharsemicolon}{\kern0pt}\ \isavar{W}\ \isavar{e}{\isacharsemicolon}{\kern0pt}\ \isavar{ent}\ \isavar{{\isasymGamma}}\ {\isacharparenleft}{\kern0pt}\isactrlbold {\isasymnot}\isaconst{fo{\isacharunderscore}{\kern0pt}struct{\isachardot}{\kern0pt}zsx{\isacharunderscore}{\kern0pt}Sat}\ \isavar{Qf}\ \isavar{Ep}\ \isavar{At}\ {\isacharparenleft}{\kern0pt}\isaconst{rga{\isachardot}{\kern0pt}zsx{\isacharunderscore}{\kern0pt}mkIn}\ {\isacharparenleft}{\kern0pt}\isaconst{rga{\isachardot}{\kern0pt}zsx{\isacharunderscore}{\kern0pt}vc}\ \isavar{i}{\isacharparenright}{\kern0pt}\ {\isacharparenleft}{\kern0pt}\isaconst{rga{\isachardot}{\kern0pt}zsx{\isacharunderscore}{\kern0pt}vc}\ \isavar{j}{\isacharparenright}{\kern0pt}{\isacharparenright}{\kern0pt}\ \isavar{e}{\isacharparenright}{\kern0pt}{\isasymrbrakk}\ {\isasymLongrightarrow}\ \isavar{ent}\ \isavar{{\isasymGamma}}\ {\isacharparenleft}{\kern0pt}\isactrlbold {\isasymnot}\isavar{At}\ {\isacharparenleft}{\kern0pt}\isaconst{rga{\isachardot}{\kern0pt}zsx{\isacharunderscore}{\kern0pt}mkIn}\ {\isacharparenleft}{\kern0pt}\isaconst{rga{\isachardot}{\kern0pt}zsx{\isacharunderscore}{\kern0pt}vc}\ \isavar{i}{\isacharparenright}{\kern0pt}\ {\isacharparenleft}{\kern0pt}\isaconst{rga{\isachardot}{\kern0pt}zsx{\isacharunderscore}{\kern0pt}vc}\ \isavar{j}{\isacharparenright}{\kern0pt}{\isacharparenright}{\kern0pt}\ \isavar{e}{\isacharparenright}{\kern0pt}\isasep\isanewline%
}%
\SNIP{Hybrids-Paper-Statements:thm:zsx-inv-In+1-4}{%
{\isasymlbrakk}\isaconst{fo{\isacharunderscore}{\kern0pt}struct}\ \isavar{W}\ \isavar{HS}\ \isavar{ent}\ \isavar{Dm}\ \isavar{Eq}\ \isavar{Qf}\ \isavar{Ep}\ \isavar{ehC}\ \isavar{etC}\ \isavar{E{\isadigit{0}}{\isachardot}{\kern0pt}{\isadigit{0}}}\ \isavar{Cn}\ \isavar{At}{\isacharsemicolon}{\kern0pt}\ \isavar{ent}\ \isavar{{\isasymGamma}}\ {\isacharparenleft}{\kern0pt}\isavar{i}\ \isactrlbold N{\isacharparenright}{\kern0pt}{\isacharsemicolon}{\kern0pt}\ \isavar{ent}\ \isavar{{\isasymGamma}}\ {\isacharparenleft}{\kern0pt}\isavar{j}\ \isactrlbold N{\isacharparenright}{\kern0pt}{\isacharsemicolon}{\kern0pt}\ \isaconst{wft}\ \isavar{i}{\isacharsemicolon}{\kern0pt}\ \isaconst{wft}\ \isavar{j}{\isacharsemicolon}{\kern0pt}\ \isavar{W}\ \isavar{e}{\isacharsemicolon}{\kern0pt}\ \isavar{ent}\ \isavar{{\isasymGamma}}\ {\isacharparenleft}{\kern0pt}\isactrlbold {\isasymnot}\isavar{At}\ {\isacharparenleft}{\kern0pt}\isaconst{rga{\isachardot}{\kern0pt}zsx{\isacharunderscore}{\kern0pt}mkIn}\ {\isacharparenleft}{\kern0pt}\isaconst{rga{\isachardot}{\kern0pt}zsx{\isacharunderscore}{\kern0pt}vc}\ \isavar{i}{\isacharparenright}{\kern0pt}\ {\isacharparenleft}{\kern0pt}\isaconst{rga{\isachardot}{\kern0pt}zsx{\isacharunderscore}{\kern0pt}vc}\ \isavar{j}{\isacharparenright}{\kern0pt}{\isacharparenright}{\kern0pt}\ \isavar{e}{\isacharparenright}{\kern0pt}{\isasymrbrakk}\ {\isasymLongrightarrow}\ \isavar{ent}\ \isavar{{\isasymGamma}}\ {\isacharparenleft}{\kern0pt}\isactrlbold {\isasymnot}\isaconst{fo{\isacharunderscore}{\kern0pt}struct{\isachardot}{\kern0pt}zsx{\isacharunderscore}{\kern0pt}Sat}\ \isavar{Qf}\ \isavar{Ep}\ \isavar{At}\ {\isacharparenleft}{\kern0pt}\isaconst{rga{\isachardot}{\kern0pt}zsx{\isacharunderscore}{\kern0pt}mkIn}\ {\isacharparenleft}{\kern0pt}\isaconst{rga{\isachardot}{\kern0pt}zsx{\isacharunderscore}{\kern0pt}vc}\ \isavar{i}{\isacharparenright}{\kern0pt}\ {\isacharparenleft}{\kern0pt}\isaconst{rga{\isachardot}{\kern0pt}zsx{\isacharunderscore}{\kern0pt}vc}\ \isavar{j}{\isacharparenright}{\kern0pt}{\isacharparenright}{\kern0pt}\ \isavar{e}{\isacharparenright}{\kern0pt}}%
}%
\SNIP{Hybrids-Paper-Statements:thm:zsx-inv-Neg+1-0}{%
\isakeywordONE{thm}\isamarkupfalse%
\ zsx{\isacharunderscore}{\kern0pt}inv{\isacharunderscore}{\kern0pt}Neg%
\isanewline%
}%
\SNIP{Hybrids-Paper-Statements:thm:zsx-inv-Neg+1-1}{%
\isa{{\isasymlbrakk}\isaconst{fo{\isacharunderscore}{\kern0pt}struct}\ \isavar{W}\ \isavar{HS}\ \isavar{ent}\ \isavar{Dm}\ \isavar{Eq}\ \isavar{Qf}\ \isavar{Ep}\ \isavar{ehC}\ \isavar{etC}\ \isavar{E{\isadigit{0}}{\isachardot}{\kern0pt}{\isadigit{0}}}\ \isavar{Cn}\ \isavar{At}{\isacharsemicolon}{\kern0pt}\ \isavar{ent}\ \isavar{{\isasymGamma}}\ {\isacharparenleft}{\kern0pt}\isavar{d}\ \isactrlbold N{\isacharparenright}{\kern0pt}{\isacharsemicolon}{\kern0pt}\ \isaconst{wft}\ \isavar{d}{\isacharsemicolon}{\kern0pt}\ \isavar{W}\ \isavar{e}{\isacharsemicolon}{\kern0pt}\ \isavar{ent}\ \isavar{{\isasymGamma}}\ {\isacharparenleft}{\kern0pt}\isaconst{fo{\isacharunderscore}{\kern0pt}struct{\isachardot}{\kern0pt}zsx{\isacharunderscore}{\kern0pt}Sat}\ \isavar{Qf}\ \isavar{Ep}\ \isavar{At}\ {\isacharparenleft}{\kern0pt}\isaconst{rga{\isachardot}{\kern0pt}mkNegS}\ \isavar{d}{\isacharparenright}{\kern0pt}\ \isavar{e}{\isacharparenright}{\kern0pt}{\isasymrbrakk}\ {\isasymLongrightarrow}\ \isavar{ent}\ \isavar{{\isasymGamma}}\ {\isacharparenleft}{\kern0pt}\isactrlbold {\isasymnot}\isaconst{fo{\isacharunderscore}{\kern0pt}struct{\isachardot}{\kern0pt}zsx{\isacharunderscore}{\kern0pt}Sat}\ \isavar{Qf}\ \isavar{Ep}\ \isavar{At}\ \isavar{d}\ \isavar{e}{\isacharparenright}{\kern0pt}\isasep\isanewline%
}%
\SNIP{Hybrids-Paper-Statements:thm:zsx-inv-Neg+1-2}{%
{\isasymlbrakk}\isaconst{fo{\isacharunderscore}{\kern0pt}struct}\ \isavar{W}\ \isavar{HS}\ \isavar{ent}\ \isavar{Dm}\ \isavar{Eq}\ \isavar{Qf}\ \isavar{Ep}\ \isavar{ehC}\ \isavar{etC}\ \isavar{E{\isadigit{0}}{\isachardot}{\kern0pt}{\isadigit{0}}}\ \isavar{Cn}\ \isavar{At}{\isacharsemicolon}{\kern0pt}\ \isavar{ent}\ \isavar{{\isasymGamma}}\ {\isacharparenleft}{\kern0pt}\isavar{d}\ \isactrlbold N{\isacharparenright}{\kern0pt}{\isacharsemicolon}{\kern0pt}\ \isaconst{wft}\ \isavar{d}{\isacharsemicolon}{\kern0pt}\ \isavar{W}\ \isavar{e}{\isacharsemicolon}{\kern0pt}\ \isavar{ent}\ \isavar{{\isasymGamma}}\ {\isacharparenleft}{\kern0pt}\isactrlbold {\isasymnot}\isaconst{fo{\isacharunderscore}{\kern0pt}struct{\isachardot}{\kern0pt}zsx{\isacharunderscore}{\kern0pt}Sat}\ \isavar{Qf}\ \isavar{Ep}\ \isavar{At}\ \isavar{d}\ \isavar{e}{\isacharparenright}{\kern0pt}{\isasymrbrakk}\ {\isasymLongrightarrow}\ \isavar{ent}\ \isavar{{\isasymGamma}}\ {\isacharparenleft}{\kern0pt}\isaconst{fo{\isacharunderscore}{\kern0pt}struct{\isachardot}{\kern0pt}zsx{\isacharunderscore}{\kern0pt}Sat}\ \isavar{Qf}\ \isavar{Ep}\ \isavar{At}\ {\isacharparenleft}{\kern0pt}\isaconst{rga{\isachardot}{\kern0pt}mkNegS}\ \isavar{d}{\isacharparenright}{\kern0pt}\ \isavar{e}{\isacharparenright}{\kern0pt}\isasep\isanewline%
}%
\SNIP{Hybrids-Paper-Statements:thm:zsx-inv-Neg+1-3}{%
{\isasymlbrakk}\isaconst{fo{\isacharunderscore}{\kern0pt}struct}\ \isavar{W}\ \isavar{HS}\ \isavar{ent}\ \isavar{Dm}\ \isavar{Eq}\ \isavar{Qf}\ \isavar{Ep}\ \isavar{ehC}\ \isavar{etC}\ \isavar{E{\isadigit{0}}{\isachardot}{\kern0pt}{\isadigit{0}}}\ \isavar{Cn}\ \isavar{At}{\isacharsemicolon}{\kern0pt}\ \isavar{ent}\ \isavar{{\isasymGamma}}\ {\isacharparenleft}{\kern0pt}\isavar{d}\ \isactrlbold N{\isacharparenright}{\kern0pt}{\isacharsemicolon}{\kern0pt}\ \isaconst{wft}\ \isavar{d}{\isacharsemicolon}{\kern0pt}\ \isavar{W}\ \isavar{e}{\isacharsemicolon}{\kern0pt}\ \isavar{ent}\ \isavar{{\isasymGamma}}\ {\isacharparenleft}{\kern0pt}\isactrlbold {\isasymnot}\isaconst{fo{\isacharunderscore}{\kern0pt}struct{\isachardot}{\kern0pt}zsx{\isacharunderscore}{\kern0pt}Sat}\ \isavar{Qf}\ \isavar{Ep}\ \isavar{At}\ {\isacharparenleft}{\kern0pt}\isaconst{rga{\isachardot}{\kern0pt}mkNegS}\ \isavar{d}{\isacharparenright}{\kern0pt}\ \isavar{e}{\isacharparenright}{\kern0pt}{\isasymrbrakk}\ {\isasymLongrightarrow}\ \isavar{ent}\ \isavar{{\isasymGamma}}\ {\isacharparenleft}{\kern0pt}\isaconst{fo{\isacharunderscore}{\kern0pt}struct{\isachardot}{\kern0pt}zsx{\isacharunderscore}{\kern0pt}Sat}\ \isavar{Qf}\ \isavar{Ep}\ \isavar{At}\ \isavar{d}\ \isavar{e}{\isacharparenright}{\kern0pt}\isasep\isanewline%
}%
\SNIP{Hybrids-Paper-Statements:thm:zsx-inv-Neg+1-4}{%
{\isasymlbrakk}\isaconst{fo{\isacharunderscore}{\kern0pt}struct}\ \isavar{W}\ \isavar{HS}\ \isavar{ent}\ \isavar{Dm}\ \isavar{Eq}\ \isavar{Qf}\ \isavar{Ep}\ \isavar{ehC}\ \isavar{etC}\ \isavar{E{\isadigit{0}}{\isachardot}{\kern0pt}{\isadigit{0}}}\ \isavar{Cn}\ \isavar{At}{\isacharsemicolon}{\kern0pt}\ \isavar{ent}\ \isavar{{\isasymGamma}}\ {\isacharparenleft}{\kern0pt}\isavar{d}\ \isactrlbold N{\isacharparenright}{\kern0pt}{\isacharsemicolon}{\kern0pt}\ \isaconst{wft}\ \isavar{d}{\isacharsemicolon}{\kern0pt}\ \isavar{W}\ \isavar{e}{\isacharsemicolon}{\kern0pt}\ \isavar{ent}\ \isavar{{\isasymGamma}}\ {\isacharparenleft}{\kern0pt}\isaconst{fo{\isacharunderscore}{\kern0pt}struct{\isachardot}{\kern0pt}zsx{\isacharunderscore}{\kern0pt}Sat}\ \isavar{Qf}\ \isavar{Ep}\ \isavar{At}\ \isavar{d}\ \isavar{e}{\isacharparenright}{\kern0pt}{\isasymrbrakk}\ {\isasymLongrightarrow}\ \isavar{ent}\ \isavar{{\isasymGamma}}\ {\isacharparenleft}{\kern0pt}\isactrlbold {\isasymnot}\isaconst{fo{\isacharunderscore}{\kern0pt}struct{\isachardot}{\kern0pt}zsx{\isacharunderscore}{\kern0pt}Sat}\ \isavar{Qf}\ \isavar{Ep}\ \isavar{At}\ {\isacharparenleft}{\kern0pt}\isaconst{rga{\isachardot}{\kern0pt}mkNegS}\ \isavar{d}{\isacharparenright}{\kern0pt}\ \isavar{e}{\isacharparenright}{\kern0pt}}%
}%
\SNIP{Hybrids-Paper-Statements:thm:zsx-inv-Or+1-0}{%
\isakeywordONE{thm}\isamarkupfalse%
\ zsx{\isacharunderscore}{\kern0pt}inv{\isacharunderscore}{\kern0pt}Or%
\isanewline%
}%
\SNIP{Hybrids-Paper-Statements:thm:zsx-inv-Or+1-1}{%
\isa{{\isasymlbrakk}\isaconst{fo{\isacharunderscore}{\kern0pt}struct}\ \isavar{W}\ \isavar{HS}\ \isavar{ent}\ \isavar{Dm}\ \isavar{Eq}\ \isavar{Qf}\ \isavar{Ep}\ \isavar{ehC}\ \isavar{etC}\ \isavar{E{\isadigit{0}}{\isachardot}{\kern0pt}{\isadigit{0}}}\ \isavar{Cn}\ \isavar{At}{\isacharsemicolon}{\kern0pt}\ \isavar{ent}\ \isavar{{\isasymGamma}}\ {\isacharparenleft}{\kern0pt}\isavar{a}\ \isactrlbold N{\isacharparenright}{\kern0pt}{\isacharsemicolon}{\kern0pt}\ \isavar{ent}\ \isavar{{\isasymGamma}}\ {\isacharparenleft}{\kern0pt}\isavar{b}\ \isactrlbold N{\isacharparenright}{\kern0pt}{\isacharsemicolon}{\kern0pt}\ \isaconst{wft}\ \isavar{a}{\isacharsemicolon}{\kern0pt}\ \isaconst{wft}\ \isavar{b}{\isacharsemicolon}{\kern0pt}\ \isavar{W}\ \isavar{e}{\isacharsemicolon}{\kern0pt}\ \isavar{ent}\ \isavar{{\isasymGamma}}\ {\isacharparenleft}{\kern0pt}\isaconst{fo{\isacharunderscore}{\kern0pt}struct{\isachardot}{\kern0pt}zsx{\isacharunderscore}{\kern0pt}Sat}\ \isavar{Qf}\ \isavar{Ep}\ \isavar{At}\ {\isacharparenleft}{\kern0pt}\isaconst{rga{\isachardot}{\kern0pt}mkOrS}\ \isavar{a}\ \isavar{b}{\isacharparenright}{\kern0pt}\ \isavar{e}{\isacharparenright}{\kern0pt}{\isasymrbrakk}\ {\isasymLongrightarrow}\ \isavar{ent}\ \isavar{{\isasymGamma}}\ {\isacharparenleft}{\kern0pt}\isaconst{fo{\isacharunderscore}{\kern0pt}struct{\isachardot}{\kern0pt}zsx{\isacharunderscore}{\kern0pt}Sat}\ \isavar{Qf}\ \isavar{Ep}\ \isavar{At}\ \isavar{a}\ \isavar{e}\ \isactrlbold {\isasymor}\ \isaconst{fo{\isacharunderscore}{\kern0pt}struct{\isachardot}{\kern0pt}zsx{\isacharunderscore}{\kern0pt}Sat}\ \isavar{Qf}\ \isavar{Ep}\ \isavar{At}\ \isavar{b}\ \isavar{e}{\isacharparenright}{\kern0pt}\isasep\isanewline%
}%
\SNIP{Hybrids-Paper-Statements:thm:zsx-inv-Or+1-2}{%
{\isasymlbrakk}\isaconst{fo{\isacharunderscore}{\kern0pt}struct}\ \isavar{W}\ \isavar{HS}\ \isavar{ent}\ \isavar{Dm}\ \isavar{Eq}\ \isavar{Qf}\ \isavar{Ep}\ \isavar{ehC}\ \isavar{etC}\ \isavar{E{\isadigit{0}}{\isachardot}{\kern0pt}{\isadigit{0}}}\ \isavar{Cn}\ \isavar{At}{\isacharsemicolon}{\kern0pt}\ \isavar{ent}\ \isavar{{\isasymGamma}}\ {\isacharparenleft}{\kern0pt}\isavar{a}\ \isactrlbold N{\isacharparenright}{\kern0pt}{\isacharsemicolon}{\kern0pt}\ \isavar{ent}\ \isavar{{\isasymGamma}}\ {\isacharparenleft}{\kern0pt}\isavar{b}\ \isactrlbold N{\isacharparenright}{\kern0pt}{\isacharsemicolon}{\kern0pt}\ \isaconst{wft}\ \isavar{a}{\isacharsemicolon}{\kern0pt}\ \isaconst{wft}\ \isavar{b}{\isacharsemicolon}{\kern0pt}\ \isavar{W}\ \isavar{e}{\isacharsemicolon}{\kern0pt}\ \isavar{ent}\ \isavar{{\isasymGamma}}\ {\isacharparenleft}{\kern0pt}\isaconst{fo{\isacharunderscore}{\kern0pt}struct{\isachardot}{\kern0pt}zsx{\isacharunderscore}{\kern0pt}Sat}\ \isavar{Qf}\ \isavar{Ep}\ \isavar{At}\ \isavar{a}\ \isavar{e}\ \isactrlbold {\isasymor}\ \isaconst{fo{\isacharunderscore}{\kern0pt}struct{\isachardot}{\kern0pt}zsx{\isacharunderscore}{\kern0pt}Sat}\ \isavar{Qf}\ \isavar{Ep}\ \isavar{At}\ \isavar{b}\ \isavar{e}{\isacharparenright}{\kern0pt}{\isasymrbrakk}\ {\isasymLongrightarrow}\ \isavar{ent}\ \isavar{{\isasymGamma}}\ {\isacharparenleft}{\kern0pt}\isaconst{fo{\isacharunderscore}{\kern0pt}struct{\isachardot}{\kern0pt}zsx{\isacharunderscore}{\kern0pt}Sat}\ \isavar{Qf}\ \isavar{Ep}\ \isavar{At}\ {\isacharparenleft}{\kern0pt}\isaconst{rga{\isachardot}{\kern0pt}mkOrS}\ \isavar{a}\ \isavar{b}{\isacharparenright}{\kern0pt}\ \isavar{e}{\isacharparenright}{\kern0pt}\isasep\isanewline%
}%
\SNIP{Hybrids-Paper-Statements:thm:zsx-inv-Or+1-3}{%
{\isasymlbrakk}\isaconst{fo{\isacharunderscore}{\kern0pt}struct}\ \isavar{W}\ \isavar{HS}\ \isavar{ent}\ \isavar{Dm}\ \isavar{Eq}\ \isavar{Qf}\ \isavar{Ep}\ \isavar{ehC}\ \isavar{etC}\ \isavar{E{\isadigit{0}}{\isachardot}{\kern0pt}{\isadigit{0}}}\ \isavar{Cn}\ \isavar{At}{\isacharsemicolon}{\kern0pt}\ \isavar{ent}\ \isavar{{\isasymGamma}}\ {\isacharparenleft}{\kern0pt}\isavar{a}\ \isactrlbold N{\isacharparenright}{\kern0pt}{\isacharsemicolon}{\kern0pt}\ \isavar{ent}\ \isavar{{\isasymGamma}}\ {\isacharparenleft}{\kern0pt}\isavar{b}\ \isactrlbold N{\isacharparenright}{\kern0pt}{\isacharsemicolon}{\kern0pt}\ \isaconst{wft}\ \isavar{a}{\isacharsemicolon}{\kern0pt}\ \isaconst{wft}\ \isavar{b}{\isacharsemicolon}{\kern0pt}\ \isavar{W}\ \isavar{e}{\isacharsemicolon}{\kern0pt}\ \isavar{ent}\ \isavar{{\isasymGamma}}\ {\isacharparenleft}{\kern0pt}\isactrlbold {\isasymnot}\isaconst{fo{\isacharunderscore}{\kern0pt}struct{\isachardot}{\kern0pt}zsx{\isacharunderscore}{\kern0pt}Sat}\ \isavar{Qf}\ \isavar{Ep}\ \isavar{At}\ {\isacharparenleft}{\kern0pt}\isaconst{rga{\isachardot}{\kern0pt}mkOrS}\ \isavar{a}\ \isavar{b}{\isacharparenright}{\kern0pt}\ \isavar{e}{\isacharparenright}{\kern0pt}{\isasymrbrakk}\ {\isasymLongrightarrow}\ \isavar{ent}\ \isavar{{\isasymGamma}}\ {\isacharparenleft}{\kern0pt}\isactrlbold {\isasymnot}\isaconst{fo{\isacharunderscore}{\kern0pt}struct{\isachardot}{\kern0pt}zsx{\isacharunderscore}{\kern0pt}Sat}\ \isavar{Qf}\ \isavar{Ep}\ \isavar{At}\ \isavar{a}\ \isavar{e}{\isacharparenright}{\kern0pt}\isasep\isanewline%
}%
\SNIP{Hybrids-Paper-Statements:thm:zsx-inv-Or+1-4}{%
{\isasymlbrakk}\isaconst{fo{\isacharunderscore}{\kern0pt}struct}\ \isavar{W}\ \isavar{HS}\ \isavar{ent}\ \isavar{Dm}\ \isavar{Eq}\ \isavar{Qf}\ \isavar{Ep}\ \isavar{ehC}\ \isavar{etC}\ \isavar{E{\isadigit{0}}{\isachardot}{\kern0pt}{\isadigit{0}}}\ \isavar{Cn}\ \isavar{At}{\isacharsemicolon}{\kern0pt}\ \isavar{ent}\ \isavar{{\isasymGamma}}\ {\isacharparenleft}{\kern0pt}\isavar{a}\ \isactrlbold N{\isacharparenright}{\kern0pt}{\isacharsemicolon}{\kern0pt}\ \isavar{ent}\ \isavar{{\isasymGamma}}\ {\isacharparenleft}{\kern0pt}\isavar{b}\ \isactrlbold N{\isacharparenright}{\kern0pt}{\isacharsemicolon}{\kern0pt}\ \isaconst{wft}\ \isavar{a}{\isacharsemicolon}{\kern0pt}\ \isaconst{wft}\ \isavar{b}{\isacharsemicolon}{\kern0pt}\ \isavar{W}\ \isavar{e}{\isacharsemicolon}{\kern0pt}\ \isavar{ent}\ \isavar{{\isasymGamma}}\ {\isacharparenleft}{\kern0pt}\isactrlbold {\isasymnot}\isaconst{fo{\isacharunderscore}{\kern0pt}struct{\isachardot}{\kern0pt}zsx{\isacharunderscore}{\kern0pt}Sat}\ \isavar{Qf}\ \isavar{Ep}\ \isavar{At}\ {\isacharparenleft}{\kern0pt}\isaconst{rga{\isachardot}{\kern0pt}mkOrS}\ \isavar{a}\ \isavar{b}{\isacharparenright}{\kern0pt}\ \isavar{e}{\isacharparenright}{\kern0pt}{\isasymrbrakk}\ {\isasymLongrightarrow}\ \isavar{ent}\ \isavar{{\isasymGamma}}\ {\isacharparenleft}{\kern0pt}\isactrlbold {\isasymnot}\isaconst{fo{\isacharunderscore}{\kern0pt}struct{\isachardot}{\kern0pt}zsx{\isacharunderscore}{\kern0pt}Sat}\ \isavar{Qf}\ \isavar{Ep}\ \isavar{At}\ \isavar{b}\ \isavar{e}{\isacharparenright}{\kern0pt}\isasep\isanewline%
}%
\SNIP{Hybrids-Paper-Statements:thm:zsx-inv-Or+1-5}{%
{\isasymlbrakk}\isaconst{fo{\isacharunderscore}{\kern0pt}struct}\ \isavar{W}\ \isavar{HS}\ \isavar{ent}\ \isavar{Dm}\ \isavar{Eq}\ \isavar{Qf}\ \isavar{Ep}\ \isavar{ehC}\ \isavar{etC}\ \isavar{E{\isadigit{0}}{\isachardot}{\kern0pt}{\isadigit{0}}}\ \isavar{Cn}\ \isavar{At}{\isacharsemicolon}{\kern0pt}\ \isavar{ent}\ \isavar{{\isasymGamma}}\ {\isacharparenleft}{\kern0pt}\isavar{a}\ \isactrlbold N{\isacharparenright}{\kern0pt}{\isacharsemicolon}{\kern0pt}\ \isavar{ent}\ \isavar{{\isasymGamma}}\ {\isacharparenleft}{\kern0pt}\isavar{b}\ \isactrlbold N{\isacharparenright}{\kern0pt}{\isacharsemicolon}{\kern0pt}\ \isaconst{wft}\ \isavar{a}{\isacharsemicolon}{\kern0pt}\ \isaconst{wft}\ \isavar{b}{\isacharsemicolon}{\kern0pt}\ \isavar{W}\ \isavar{e}{\isacharsemicolon}{\kern0pt}\ \isavar{ent}\ \isavar{{\isasymGamma}}\ {\isacharparenleft}{\kern0pt}\isactrlbold {\isasymnot}\isaconst{fo{\isacharunderscore}{\kern0pt}struct{\isachardot}{\kern0pt}zsx{\isacharunderscore}{\kern0pt}Sat}\ \isavar{Qf}\ \isavar{Ep}\ \isavar{At}\ \isavar{a}\ \isavar{e}{\isacharparenright}{\kern0pt}{\isacharsemicolon}{\kern0pt}\ \isavar{ent}\ \isavar{{\isasymGamma}}\ {\isacharparenleft}{\kern0pt}\isactrlbold {\isasymnot}\isaconst{fo{\isacharunderscore}{\kern0pt}struct{\isachardot}{\kern0pt}zsx{\isacharunderscore}{\kern0pt}Sat}\ \isavar{Qf}\ \isavar{Ep}\ \isavar{At}\ \isavar{b}\ \isavar{e}{\isacharparenright}{\kern0pt}{\isasymrbrakk}\ {\isasymLongrightarrow}\ \isavar{ent}\ \isavar{{\isasymGamma}}\ {\isacharparenleft}{\kern0pt}\isactrlbold {\isasymnot}\isaconst{fo{\isacharunderscore}{\kern0pt}struct{\isachardot}{\kern0pt}zsx{\isacharunderscore}{\kern0pt}Sat}\ \isavar{Qf}\ \isavar{Ep}\ \isavar{At}\ {\isacharparenleft}{\kern0pt}\isaconst{rga{\isachardot}{\kern0pt}mkOrS}\ \isavar{a}\ \isavar{b}{\isacharparenright}{\kern0pt}\ \isavar{e}{\isacharparenright}{\kern0pt}}%
}%
\SNIP{Hybrids-Paper-Statements:thm:zsx-unf+1-0}{%
\isakeywordONE{thm}\isamarkupfalse%
\ zsx{\isacharunderscore}{\kern0pt}unf%
\isanewline%
}%
\SNIP{Hybrids-Paper-Statements:thm:zsx-unf+1-1}{%
\isa{{\isasymlbrakk}\isaconst{fo{\isacharunderscore}{\kern0pt}struct}\ \isavar{W}\ \isavar{HS}\ \isavar{ent}\ \isavar{Dm}\ \isavar{Eq}\ \isavar{Qf}\ \isavar{Ep}\ \isavar{ehC}\ \isavar{etC}\ \isavar{E{\isadigit{0}}{\isachardot}{\kern0pt}{\isadigit{0}}}\ \isavar{Cn}\ \isavar{At}{\isacharsemicolon}{\kern0pt}\ \isavar{W}\ \isavar{c}{\isacharsemicolon}{\kern0pt}\ \isavar{W}\ \isavar{e}{\isacharsemicolon}{\kern0pt}\ \isavar{ent}\ \isavar{{\isasymGamma}}\ {\isacharparenleft}{\kern0pt}\isaconst{fo{\isacharunderscore}{\kern0pt}struct{\isachardot}{\kern0pt}zsx{\isacharunderscore}{\kern0pt}cl}\ \isavar{Qf}\ \isavar{Ep}\ \isavar{At}\ \isavar{c}\ \isavar{e}{\isacharparenright}{\kern0pt}{\isasymrbrakk}\ {\isasymLongrightarrow}\ \isavar{ent}\ \isavar{{\isasymGamma}}\ {\isacharparenleft}{\kern0pt}\isaconst{fo{\isacharunderscore}{\kern0pt}struct{\isachardot}{\kern0pt}zsx{\isacharunderscore}{\kern0pt}Sat}\ \isavar{Qf}\ \isavar{Ep}\ \isavar{At}\ \isavar{c}\ \isavar{e}{\isacharparenright}{\kern0pt}\isasep\isanewline%
}%
\SNIP{Hybrids-Paper-Statements:thm:zsx-unf+1-2}{%
{\isasymlbrakk}\isaconst{fo{\isacharunderscore}{\kern0pt}struct}\ \isavar{W}\ \isavar{HS}\ \isavar{ent}\ \isavar{Dm}\ \isavar{Eq}\ \isavar{Qf}\ \isavar{Ep}\ \isavar{ehC}\ \isavar{etC}\ \isavar{E{\isadigit{0}}{\isachardot}{\kern0pt}{\isadigit{0}}}\ \isavar{Cn}\ \isavar{At}{\isacharsemicolon}{\kern0pt}\ \isavar{W}\ \isavar{c}{\isacharsemicolon}{\kern0pt}\ \isavar{W}\ \isavar{e}{\isacharsemicolon}{\kern0pt}\ \isavar{ent}\ \isavar{{\isasymGamma}}\ {\isacharparenleft}{\kern0pt}\isaconst{fo{\isacharunderscore}{\kern0pt}struct{\isachardot}{\kern0pt}zsx{\isacharunderscore}{\kern0pt}Sat}\ \isavar{Qf}\ \isavar{Ep}\ \isavar{At}\ \isavar{c}\ \isavar{e}{\isacharparenright}{\kern0pt}{\isasymrbrakk}\ {\isasymLongrightarrow}\ \isavar{ent}\ \isavar{{\isasymGamma}}\ {\isacharparenleft}{\kern0pt}\isaconst{fo{\isacharunderscore}{\kern0pt}struct{\isachardot}{\kern0pt}zsx{\isacharunderscore}{\kern0pt}cl}\ \isavar{Qf}\ \isavar{Ep}\ \isavar{At}\ \isavar{c}\ \isavar{e}{\isacharparenright}{\kern0pt}\isasep\isanewline%
}%
\SNIP{Hybrids-Paper-Statements:thm:zsx-unf+1-3}{%
{\isasymlbrakk}\isaconst{fo{\isacharunderscore}{\kern0pt}struct}\ \isavar{W}\ \isavar{HS}\ \isavar{ent}\ \isavar{Dm}\ \isavar{Eq}\ \isavar{Qf}\ \isavar{Ep}\ \isavar{ehC}\ \isavar{etC}\ \isavar{E{\isadigit{0}}{\isachardot}{\kern0pt}{\isadigit{0}}}\ \isavar{Cn}\ \isavar{At}{\isacharsemicolon}{\kern0pt}\ \isavar{W}\ \isavar{c}{\isacharsemicolon}{\kern0pt}\ \isavar{W}\ \isavar{e}{\isacharsemicolon}{\kern0pt}\ \isavar{ent}\ \isavar{{\isasymGamma}}\ {\isacharparenleft}{\kern0pt}\isactrlbold {\isasymnot}\isaconst{fo{\isacharunderscore}{\kern0pt}struct{\isachardot}{\kern0pt}zsx{\isacharunderscore}{\kern0pt}Sat}\ \isavar{Qf}\ \isavar{Ep}\ \isavar{At}\ \isavar{c}\ \isavar{e}{\isacharparenright}{\kern0pt}{\isasymrbrakk}\ {\isasymLongrightarrow}\ \isavar{ent}\ \isavar{{\isasymGamma}}\ {\isacharparenleft}{\kern0pt}\isactrlbold {\isasymnot}\isaconst{fo{\isacharunderscore}{\kern0pt}struct{\isachardot}{\kern0pt}zsx{\isacharunderscore}{\kern0pt}cl}\ \isavar{Qf}\ \isavar{Ep}\ \isavar{At}\ \isavar{c}\ \isavar{e}{\isacharparenright}{\kern0pt}\isasep\isanewline%
}%
\SNIP{Hybrids-Paper-Statements:thm:zsx-unf+1-4}{%
{\isasymlbrakk}\isaconst{fo{\isacharunderscore}{\kern0pt}struct}\ \isavar{W}\ \isavar{HS}\ \isavar{ent}\ \isavar{Dm}\ \isavar{Eq}\ \isavar{Qf}\ \isavar{Ep}\ \isavar{ehC}\ \isavar{etC}\ \isavar{E{\isadigit{0}}{\isachardot}{\kern0pt}{\isadigit{0}}}\ \isavar{Cn}\ \isavar{At}{\isacharsemicolon}{\kern0pt}\ \isavar{W}\ \isavar{c}{\isacharsemicolon}{\kern0pt}\ \isavar{W}\ \isavar{e}{\isacharsemicolon}{\kern0pt}\ \isavar{ent}\ \isavar{{\isasymGamma}}\ {\isacharparenleft}{\kern0pt}\isactrlbold {\isasymnot}\isaconst{fo{\isacharunderscore}{\kern0pt}struct{\isachardot}{\kern0pt}zsx{\isacharunderscore}{\kern0pt}cl}\ \isavar{Qf}\ \isavar{Ep}\ \isavar{At}\ \isavar{c}\ \isavar{e}{\isacharparenright}{\kern0pt}{\isasymrbrakk}\ {\isasymLongrightarrow}\ \isavar{ent}\ \isavar{{\isasymGamma}}\ {\isacharparenleft}{\kern0pt}\isactrlbold {\isasymnot}\isaconst{fo{\isacharunderscore}{\kern0pt}struct{\isachardot}{\kern0pt}zsx{\isacharunderscore}{\kern0pt}Sat}\ \isavar{Qf}\ \isavar{Ep}\ \isavar{At}\ \isavar{c}\ \isavar{e}{\isacharparenright}{\kern0pt}}%
}%
\SNIP{Hybrids-Paper-Statements:context:kur-fo-rec+1-0}{%
\isakeywordONE{context}\isamarkupfalse%
\ kur{\isacharunderscore}{\kern0pt}fo{\isacharunderscore}{\kern0pt}rec%
}%
\SNIP{Hybrids-Paper-Statements:thm:cz-Sat-Eq+1-0}{%
\isakeywordONE{thm}\isamarkupfalse%
\ cz{\isacharunderscore}{\kern0pt}Sat{\isacharunderscore}{\kern0pt}Eq%
\isanewline%
}%
\SNIP{Hybrids-Paper-Statements:thm:cz-Sat-Eq+1-1}{%
\isa{{\isasymlbrakk}\isaconst{kur{\isacharunderscore}{\kern0pt}fo{\isacharunderscore}{\kern0pt}rec}\ \isavar{sS}\ \isavar{sEq}\ \isavar{sMem}\ \isavar{sAll}\ \isavar{W}\ \isavar{HS}\ \isavar{ent}\ \isavar{sPair}\ \isavar{sUni}\ \isavar{sSep}\ \isavar{sEmp}\ \isavar{sRep}{\isacharsemicolon}{\kern0pt}\ \isaconst{wfcW}\ \isavar{W}\ \isavar{{\isasymGamma}}{\isacharsemicolon}{\kern0pt}\ \isavar{ent}\ \isavar{{\isasymGamma}}\ {\isacharparenleft}{\kern0pt}\isavar{i}\ \isactrlbold N{\isacharparenright}{\kern0pt}{\isacharsemicolon}{\kern0pt}\ \isavar{ent}\ \isavar{{\isasymGamma}}\ {\isacharparenleft}{\kern0pt}\isavar{j}\ \isactrlbold N{\isacharparenright}{\kern0pt}{\isacharsemicolon}{\kern0pt}\ \isaconst{wft}\ \isavar{i}{\isacharsemicolon}{\kern0pt}\ \isaconst{wft}\ \isavar{j}{\isacharsemicolon}{\kern0pt}\ \isavar{ent}\ \isavar{{\isasymGamma}}\ {\isacharparenleft}{\kern0pt}\isavar{sS}\ \isavar{e}{\isacharparenright}{\kern0pt}{\isasymrbrakk}\ {\isasymLongrightarrow}\ \isaconst{gcalc{\isacharunderscore}{\kern0pt}sig{\isachardot}{\kern0pt}zsx{\isacharunderscore}{\kern0pt}bic}\ \isavar{ent}\ \isavar{{\isasymGamma}}\ {\isacharparenleft}{\kern0pt}\isaconst{fo{\isacharunderscore}{\kern0pt}struct{\isachardot}{\kern0pt}zsx{\isacharunderscore}{\kern0pt}Sat}\ \isavar{sAll}\ {\isacharparenleft}{\kern0pt}{\isasymlambda}\isabound{x}\ \isabound{e}{\isachardot}{\kern0pt}\ \isavar{sPair}\ {\isacharparenleft}{\kern0pt}\isavar{sPair}\ \isabound{x}\ \isabound{x}{\isacharparenright}{\kern0pt}\ {\isacharparenleft}{\kern0pt}\isavar{sPair}\ \isabound{x}\ \isabound{e}{\isacharparenright}{\kern0pt}{\isacharparenright}{\kern0pt}\ {\isacharparenleft}{\kern0pt}\isaconst{kur{\isacharunderscore}{\kern0pt}fo{\isachardot}{\kern0pt}zsx{\isacharunderscore}{\kern0pt}At}\ \isavar{sEq}\ \isavar{sMem}\ \isavar{sAll}\ \isavar{sPair}\ \isavar{sUni}\ \isavar{sSep}\ \isavar{sEmp}\ \isavar{sRep}{\isacharparenright}{\kern0pt}\ {\isacharparenleft}{\kern0pt}\isaconst{rga{\isachardot}{\kern0pt}mkEqS}\ {\isacharparenleft}{\kern0pt}\isaconst{rga{\isachardot}{\kern0pt}zsx{\isacharunderscore}{\kern0pt}vc}\ \isavar{i}{\isacharparenright}{\kern0pt}\ {\isacharparenleft}{\kern0pt}\isaconst{rga{\isachardot}{\kern0pt}zsx{\isacharunderscore}{\kern0pt}vc}\ \isavar{j}{\isacharparenright}{\kern0pt}{\isacharparenright}{\kern0pt}\ \isavar{e}{\isacharparenright}{\kern0pt}\ {\isacharparenleft}{\kern0pt}\isavar{sEq}\ {\isacharparenleft}{\kern0pt}\isaconst{fo{\isacharunderscore}{\kern0pt}env{\isachardot}{\kern0pt}prj}\ {\isacharparenleft}{\kern0pt}\isaconst{kur{\isacharunderscore}{\kern0pt}set{\isachardot}{\kern0pt}kur{\isacharunderscore}{\kern0pt}eh}\ \isavar{sMem}\ \isavar{sAll}\ \isavar{sUni}\ \isavar{sSep}{\isacharparenright}{\kern0pt}\ {\isacharparenleft}{\kern0pt}\isaconst{kur{\isacharunderscore}{\kern0pt}set{\isachardot}{\kern0pt}kur{\isacharunderscore}{\kern0pt}et}\ \isavar{sEq}\ \isavar{sMem}\ \isavar{sAll}\ \isavar{sUni}\ \isavar{sSep}{\isacharparenright}{\kern0pt}\ \isavar{sEmp}\ {\isacharparenleft}{\kern0pt}\isaconst{kur{\isacharunderscore}{\kern0pt}cnd{\isachardot}{\kern0pt}kc{\isacharunderscore}{\kern0pt}Cn}\ \isavar{sPair}\ \isavar{sUni}\ \isavar{sSep}\ \isavar{sEmp}\ \isavar{sRep}{\isacharparenright}{\kern0pt}\ \isavar{i}\ \isavar{e}{\isacharparenright}{\kern0pt}\ {\isacharparenleft}{\kern0pt}\isaconst{fo{\isacharunderscore}{\kern0pt}env{\isachardot}{\kern0pt}prj}\ {\isacharparenleft}{\kern0pt}\isaconst{kur{\isacharunderscore}{\kern0pt}set{\isachardot}{\kern0pt}kur{\isacharunderscore}{\kern0pt}eh}\ \isavar{sMem}\ \isavar{sAll}\ \isavar{sUni}\ \isavar{sSep}{\isacharparenright}{\kern0pt}\ {\isacharparenleft}{\kern0pt}\isaconst{kur{\isacharunderscore}{\kern0pt}set{\isachardot}{\kern0pt}kur{\isacharunderscore}{\kern0pt}et}\ \isavar{sEq}\ \isavar{sMem}\ \isavar{sAll}\ \isavar{sUni}\ \isavar{sSep}{\isacharparenright}{\kern0pt}\ \isavar{sEmp}\ {\isacharparenleft}{\kern0pt}\isaconst{kur{\isacharunderscore}{\kern0pt}cnd{\isachardot}{\kern0pt}kc{\isacharunderscore}{\kern0pt}Cn}\ \isavar{sPair}\ \isavar{sUni}\ \isavar{sSep}\ \isavar{sEmp}\ \isavar{sRep}{\isacharparenright}{\kern0pt}\ \isavar{j}\ \isavar{e}{\isacharparenright}{\kern0pt}{\isacharparenright}{\kern0pt}}%
}%
\SNIP{Hybrids-Paper-Statements:thm:zsx-At-dec+1-0}{%
\isakeywordONE{thm}\isamarkupfalse%
\ zsx{\isacharunderscore}{\kern0pt}At{\isacharunderscore}{\kern0pt}dec%
\isanewline%
}%
\SNIP{Hybrids-Paper-Statements:thm:zsx-At-dec+1-1}{%
\isa{{\isasymlbrakk}\isaconst{kur{\isacharunderscore}{\kern0pt}fo{\isacharunderscore}{\kern0pt}rec}\ \isavar{sS}\ \isavar{sEq}\ \isavar{sMem}\ \isavar{sAll}\ \isavar{W}\ \isavar{HS}\ \isavar{ent}\ \isavar{sPair}\ \isavar{sUni}\ \isavar{sSep}\ \isavar{sEmp}\ \isavar{sRep}{\isacharsemicolon}{\kern0pt}\ \isaconst{wfcW}\ \isavar{W}\ \isavar{{\isasymGamma}}{\isacharsemicolon}{\kern0pt}\ \isavar{ent}\ \isavar{{\isasymGamma}}\ {\isacharparenleft}{\kern0pt}\isavar{c}\ \isactrlbold N{\isacharparenright}{\kern0pt}{\isacharsemicolon}{\kern0pt}\ \isaconst{wft}\ \isavar{c}{\isacharsemicolon}{\kern0pt}\ \isavar{ent}\ \isavar{{\isasymGamma}}\ {\isacharparenleft}{\kern0pt}\isavar{sS}\ \isavar{e}{\isacharparenright}{\kern0pt}{\isasymrbrakk}\ {\isasymLongrightarrow}\ \isavar{ent}\ \isavar{{\isasymGamma}}\ {\isacharparenleft}{\kern0pt}\isaconst{kur{\isacharunderscore}{\kern0pt}fo{\isachardot}{\kern0pt}zsx{\isacharunderscore}{\kern0pt}At}\ \isavar{sEq}\ \isavar{sMem}\ \isavar{sAll}\ \isavar{sPair}\ \isavar{sUni}\ \isavar{sSep}\ \isavar{sEmp}\ \isavar{sRep}\ \isavar{c}\ \isavar{e}\ \isactrlbold B{\isacharparenright}{\kern0pt}}%
}%
\SNIP{Hybrids-Paper-Statements:context:fo-struct-ren+1-0}{%
\isakeywordONE{context}\isamarkupfalse%
\ fo{\isacharunderscore}{\kern0pt}struct{\isacharunderscore}{\kern0pt}ren%
}%
\SNIP{Hybrids-Paper-Statements:thm:cz-arm-allE+1-0}{%
\isakeywordONE{thm}\isamarkupfalse%
\ cz{\isacharunderscore}{\kern0pt}arm{\isacharunderscore}{\kern0pt}allE%
\isanewline%
}%
\SNIP{Hybrids-Paper-Statements:thm:cz-arm-allE+1-1}{%
\isa{{\isasymlbrakk}\isaconst{fo{\isacharunderscore}{\kern0pt}struct{\isacharunderscore}{\kern0pt}ren}\ \isavar{W}\ \isavar{HS}\ \isavar{ent}\ \isavar{Dm}\ \isavar{Eq}\ \isavar{Qf}\ \isavar{Ep}\ \isavar{ehC}\ \isavar{etC}\ \isavar{E{\isadigit{0}}{\isachardot}{\kern0pt}{\isadigit{0}}}\ \isavar{Cn}\ \isavar{At}{\isacharsemicolon}{\kern0pt}\ \isaconst{rga{\isachardot}{\kern0pt}cz{\isacharunderscore}{\kern0pt}allE{\isacharunderscore}{\kern0pt}reads}\ \isavar{AE}{\isasymrbrakk}\ {\isasymLongrightarrow}\ {\isasymforall}\isabound{{\isasymDelta}}\ \isabound{k}{\isachardot}{\kern0pt}\ \isaconst{wfcW}\ \isavar{W}\ \isabound{{\isasymDelta}}\ {\isasymlongrightarrow}\ {\isacharparenleft}{\kern0pt}{\isasymforall}\isabound{{\isasymphi}}{\isachardot}{\kern0pt}\ \isavar{ent}\ \isavar{Gk}\ \isabound{{\isasymphi}}\ {\isasymlongrightarrow}\ \isavar{ent}\ \isabound{{\isasymDelta}}\ \isabound{{\isasymphi}}{\isacharparenright}{\kern0pt}\ {\isasymlongrightarrow}\ \isaconst{wft}\ \isabound{k}\ {\isasymlongrightarrow}\ \isavar{ent}\ \isabound{{\isasymDelta}}\ {\isacharparenleft}{\kern0pt}\isabound{k}\ \isactrlbold N{\isacharparenright}{\kern0pt}\ {\isasymlongrightarrow}\ \isavar{ent}\ \isabound{{\isasymDelta}}\ {\isacharparenleft}{\kern0pt}\isaconst{rga{\isachardot}{\kern0pt}cmp}\ \isavar{AE}\ \isactrlbold {\isasymcdot}\ \isaconst{rga{\isachardot}{\kern0pt}cpPair}\ {\isacharparenleft}{\kern0pt}\isaconst{rga{\isachardot}{\kern0pt}cpSnd}\ \isabound{k}{\isacharparenright}{\kern0pt}\ {\isacharparenleft}{\kern0pt}\isaconst{rga{\isachardot}{\kern0pt}cpFst}\ {\isacharparenleft}{\kern0pt}\isaconst{rga{\isachardot}{\kern0pt}cpFst}\ \isabound{k}{\isacharparenright}{\kern0pt}{\isacharparenright}{\kern0pt}\ \isactrlbold {\isasymcdot}\ \isaconst{rga{\isachardot}{\kern0pt}cpSnd}\ {\isacharparenleft}{\kern0pt}\isaconst{rga{\isachardot}{\kern0pt}cpFst}\ \isabound{k}{\isacharparenright}{\kern0pt}\ \isactrlbold {\isasymnoteq}\ \isactrlbold {\isadigit{0}}{\isacharparenright}{\kern0pt}\ {\isasymlongrightarrow}\ \isavar{ent}\ \isabound{{\isasymDelta}}\ {\isacharparenleft}{\kern0pt}\isaconst{rga{\isachardot}{\kern0pt}ndAllT}\ {\isacharparenleft}{\kern0pt}\isaconst{fo{\isacharunderscore}{\kern0pt}struct{\isachardot}{\kern0pt}cz{\isacharunderscore}{\kern0pt}NT}\ \isavar{Qf}\ \isavar{Ep}\ \isavar{At}{\isacharparenright}{\kern0pt}\ {\isacharparenleft}{\kern0pt}\isaconst{rga{\isachardot}{\kern0pt}cpSnd}\ \isabound{k}{\isacharparenright}{\kern0pt}{\isacharparenright}{\kern0pt}\ {\isasymlongrightarrow}\ \isavar{ent}\ \isabound{{\isasymDelta}}\ {\isacharparenleft}{\kern0pt}\isaconst{rga{\isachardot}{\kern0pt}cmp}\ {\isacharparenleft}{\kern0pt}\isaconst{rga{\isachardot}{\kern0pt}validChkD}\ \isavar{Dt}{\isacharparenright}{\kern0pt}\ \isactrlbold {\isasymcdot}\ {\isacharparenleft}{\kern0pt}\isactrlbold S\ \isabound{k}{\isacharparenright}{\kern0pt}\ \isactrlbold {\isasymcdot}\ {\isacharparenleft}{\kern0pt}\isactrlbold S\ \isabound{k}{\isacharparenright}{\kern0pt}\ \isactrlbold {\isacharequal}{\kern0pt}\ \isactrlbold n\isaconst{Suc}\ {\isadigit{0}}{\isacharparenright}{\kern0pt}\ {\isasymlongrightarrow}\ \isavar{ent}\ \isabound{{\isasymDelta}}\ {\isacharparenleft}{\kern0pt}\isaconst{fo{\isacharunderscore}{\kern0pt}struct{\isachardot}{\kern0pt}cz{\isacharunderscore}{\kern0pt}NT}\ \isavar{Qf}\ \isavar{Ep}\ \isavar{At}\ \isactrlbold {\isasymcdot}\ \isaconst{rga{\isachardot}{\kern0pt}cpFst}\ \isabound{k}{\isacharparenright}{\kern0pt}}%
}%
\SNIP{Hybrids-Paper-Statements:thm:cz-arm-allI+1-0}{%
\isakeywordONE{thm}\isamarkupfalse%
\ cz{\isacharunderscore}{\kern0pt}arm{\isacharunderscore}{\kern0pt}allI%
\isanewline%
}%
\SNIP{Hybrids-Paper-Statements:thm:cz-arm-allI+1-1}{%
\isa{{\isasymlbrakk}\isaconst{fo{\isacharunderscore}{\kern0pt}struct{\isacharunderscore}{\kern0pt}ren}\ \isavar{W}\ \isavar{HS}\ \isavar{ent}\ \isavar{Dm}\ \isavar{Eq}\ \isavar{Qf}\ \isavar{Ep}\ \isavar{ehC}\ \isavar{etC}\ \isavar{E{\isadigit{0}}{\isachardot}{\kern0pt}{\isadigit{0}}}\ \isavar{Cn}\ \isavar{At}{\isacharsemicolon}{\kern0pt}\ \isaconst{rga{\isachardot}{\kern0pt}cz{\isacharunderscore}{\kern0pt}allI{\isacharunderscore}{\kern0pt}reads}\ \isavar{AI}{\isasymrbrakk}\ {\isasymLongrightarrow}\ {\isasymforall}\isabound{{\isasymDelta}}\ \isabound{k}{\isachardot}{\kern0pt}\ \isaconst{wfcW}\ \isavar{W}\ \isabound{{\isasymDelta}}\ {\isasymlongrightarrow}\ {\isacharparenleft}{\kern0pt}{\isasymforall}\isabound{{\isasymphi}}{\isachardot}{\kern0pt}\ \isavar{ent}\ \isavar{Gk}\ \isabound{{\isasymphi}}\ {\isasymlongrightarrow}\ \isavar{ent}\ \isabound{{\isasymDelta}}\ \isabound{{\isasymphi}}{\isacharparenright}{\kern0pt}\ {\isasymlongrightarrow}\ \isaconst{wft}\ \isabound{k}\ {\isasymlongrightarrow}\ \isavar{ent}\ \isabound{{\isasymDelta}}\ {\isacharparenleft}{\kern0pt}\isabound{k}\ \isactrlbold N{\isacharparenright}{\kern0pt}\ {\isasymlongrightarrow}\ \isavar{ent}\ \isabound{{\isasymDelta}}\ {\isacharparenleft}{\kern0pt}\isaconst{rga{\isachardot}{\kern0pt}cmp}\ \isavar{AI}\ \isactrlbold {\isasymcdot}\ \isaconst{rga{\isachardot}{\kern0pt}cpPair}\ {\isacharparenleft}{\kern0pt}\isaconst{rga{\isachardot}{\kern0pt}cpSnd}\ \isabound{k}{\isacharparenright}{\kern0pt}\ {\isacharparenleft}{\kern0pt}\isaconst{rga{\isachardot}{\kern0pt}cpFst}\ {\isacharparenleft}{\kern0pt}\isaconst{rga{\isachardot}{\kern0pt}cpFst}\ \isabound{k}{\isacharparenright}{\kern0pt}{\isacharparenright}{\kern0pt}\ \isactrlbold {\isasymcdot}\ \isaconst{rga{\isachardot}{\kern0pt}cpSnd}\ {\isacharparenleft}{\kern0pt}\isaconst{rga{\isachardot}{\kern0pt}cpFst}\ \isabound{k}{\isacharparenright}{\kern0pt}\ \isactrlbold {\isasymnoteq}\ \isactrlbold {\isadigit{0}}{\isacharparenright}{\kern0pt}\ {\isasymlongrightarrow}\ \isavar{ent}\ \isabound{{\isasymDelta}}\ {\isacharparenleft}{\kern0pt}\isaconst{rga{\isachardot}{\kern0pt}ndAllT}\ {\isacharparenleft}{\kern0pt}\isaconst{fo{\isacharunderscore}{\kern0pt}struct{\isachardot}{\kern0pt}cz{\isacharunderscore}{\kern0pt}NT}\ \isavar{Qf}\ \isavar{Ep}\ \isavar{At}{\isacharparenright}{\kern0pt}\ {\isacharparenleft}{\kern0pt}\isaconst{rga{\isachardot}{\kern0pt}cpSnd}\ \isabound{k}{\isacharparenright}{\kern0pt}{\isacharparenright}{\kern0pt}\ {\isasymlongrightarrow}\ \isavar{ent}\ \isabound{{\isasymDelta}}\ {\isacharparenleft}{\kern0pt}\isaconst{rga{\isachardot}{\kern0pt}cmp}\ {\isacharparenleft}{\kern0pt}\isaconst{rga{\isachardot}{\kern0pt}validChkD}\ \isavar{Dt}{\isacharparenright}{\kern0pt}\ \isactrlbold {\isasymcdot}\ {\isacharparenleft}{\kern0pt}\isactrlbold S\ \isabound{k}{\isacharparenright}{\kern0pt}\ \isactrlbold {\isasymcdot}\ {\isacharparenleft}{\kern0pt}\isactrlbold S\ \isabound{k}{\isacharparenright}{\kern0pt}\ \isactrlbold {\isacharequal}{\kern0pt}\ \isactrlbold n\isaconst{Suc}\ {\isadigit{0}}{\isacharparenright}{\kern0pt}\ {\isasymlongrightarrow}\ \isavar{ent}\ \isabound{{\isasymDelta}}\ {\isacharparenleft}{\kern0pt}\isaconst{fo{\isacharunderscore}{\kern0pt}struct{\isachardot}{\kern0pt}cz{\isacharunderscore}{\kern0pt}NT}\ \isavar{Qf}\ \isavar{Ep}\ \isavar{At}\ \isactrlbold {\isasymcdot}\ \isaconst{rga{\isachardot}{\kern0pt}cpFst}\ \isabound{k}{\isacharparenright}{\kern0pt}}%
}%
\SNIP{Hybrids-Paper-Statements:thm:cz-arm-exE+1-0}{%
\isakeywordONE{thm}\isamarkupfalse%
\ cz{\isacharunderscore}{\kern0pt}arm{\isacharunderscore}{\kern0pt}exE%
\isanewline%
}%
\SNIP{Hybrids-Paper-Statements:thm:cz-arm-exE+1-1}{%
\isa{\isaconst{fo{\isacharunderscore}{\kern0pt}struct{\isacharunderscore}{\kern0pt}ren}\ \isavar{W}\ \isavar{HS}\ \isavar{ent}\ \isavar{Dm}\ \isavar{Eq}\ \isavar{Qf}\ \isavar{Ep}\ \isavar{ehC}\ \isavar{etC}\ \isavar{E{\isadigit{0}}{\isachardot}{\kern0pt}{\isadigit{0}}}\ \isavar{Cn}\ \isavar{At}\ {\isasymLongrightarrow}\ {\isasymforall}\isabound{{\isasymDelta}}\ \isabound{k}{\isachardot}{\kern0pt}\ \isaconst{wfcW}\ \isavar{W}\ \isabound{{\isasymDelta}}\ {\isasymlongrightarrow}\ {\isacharparenleft}{\kern0pt}{\isasymforall}\isabound{{\isasymphi}}{\isachardot}{\kern0pt}\ \isavar{ent}\ \isavar{Gk}\ \isabound{{\isasymphi}}\ {\isasymlongrightarrow}\ \isavar{ent}\ \isabound{{\isasymDelta}}\ \isabound{{\isasymphi}}{\isacharparenright}{\kern0pt}\ {\isasymlongrightarrow}\ \isaconst{wft}\ \isabound{k}\ {\isasymlongrightarrow}\ \isavar{ent}\ \isabound{{\isasymDelta}}\ {\isacharparenleft}{\kern0pt}\isabound{k}\ \isactrlbold N{\isacharparenright}{\kern0pt}\ {\isasymlongrightarrow}\ \isavar{ent}\ \isabound{{\isasymDelta}}\ {\isacharparenleft}{\kern0pt}\isaconst{rga{\isachardot}{\kern0pt}cmp}\ \isaconst{rga{\isachardot}{\kern0pt}cz{\isacharunderscore}{\kern0pt}exEIdx}\ \isactrlbold {\isasymcdot}\ \isaconst{rga{\isachardot}{\kern0pt}cpPair}\ {\isacharparenleft}{\kern0pt}\isaconst{rga{\isachardot}{\kern0pt}cpSnd}\ \isabound{k}{\isacharparenright}{\kern0pt}\ {\isacharparenleft}{\kern0pt}\isaconst{rga{\isachardot}{\kern0pt}cpFst}\ {\isacharparenleft}{\kern0pt}\isaconst{rga{\isachardot}{\kern0pt}cpFst}\ \isabound{k}{\isacharparenright}{\kern0pt}{\isacharparenright}{\kern0pt}\ \isactrlbold {\isasymcdot}\ \isaconst{rga{\isachardot}{\kern0pt}cpSnd}\ {\isacharparenleft}{\kern0pt}\isaconst{rga{\isachardot}{\kern0pt}cpFst}\ \isabound{k}{\isacharparenright}{\kern0pt}\ \isactrlbold {\isasymnoteq}\ \isactrlbold {\isadigit{0}}{\isacharparenright}{\kern0pt}\ {\isasymlongrightarrow}\ \isavar{ent}\ \isabound{{\isasymDelta}}\ {\isacharparenleft}{\kern0pt}\isaconst{rga{\isachardot}{\kern0pt}ndAllT}\ {\isacharparenleft}{\kern0pt}\isaconst{fo{\isacharunderscore}{\kern0pt}struct{\isachardot}{\kern0pt}cz{\isacharunderscore}{\kern0pt}NT}\ \isavar{Qf}\ \isavar{Ep}\ \isavar{At}{\isacharparenright}{\kern0pt}\ {\isacharparenleft}{\kern0pt}\isaconst{rga{\isachardot}{\kern0pt}cpSnd}\ \isabound{k}{\isacharparenright}{\kern0pt}{\isacharparenright}{\kern0pt}\ {\isasymlongrightarrow}\ \isavar{ent}\ \isabound{{\isasymDelta}}\ {\isacharparenleft}{\kern0pt}\isaconst{rga{\isachardot}{\kern0pt}cmp}\ {\isacharparenleft}{\kern0pt}\isaconst{rga{\isachardot}{\kern0pt}validChkD}\ \isavar{Dt}{\isacharparenright}{\kern0pt}\ \isactrlbold {\isasymcdot}\ {\isacharparenleft}{\kern0pt}\isactrlbold S\ \isabound{k}{\isacharparenright}{\kern0pt}\ \isactrlbold {\isasymcdot}\ {\isacharparenleft}{\kern0pt}\isactrlbold S\ \isabound{k}{\isacharparenright}{\kern0pt}\ \isactrlbold {\isacharequal}{\kern0pt}\ \isactrlbold n\isaconst{Suc}\ {\isadigit{0}}{\isacharparenright}{\kern0pt}\ {\isasymlongrightarrow}\ \isavar{ent}\ \isabound{{\isasymDelta}}\ {\isacharparenleft}{\kern0pt}\isaconst{fo{\isacharunderscore}{\kern0pt}struct{\isachardot}{\kern0pt}cz{\isacharunderscore}{\kern0pt}NT}\ \isavar{Qf}\ \isavar{Ep}\ \isavar{At}\ \isactrlbold {\isasymcdot}\ \isaconst{rga{\isachardot}{\kern0pt}cpFst}\ \isabound{k}{\isacharparenright}{\kern0pt}}%
}%
\SNIP{Hybrids-Paper-Statements:thm:cz-arm-exI+1-0}{%
\isakeywordONE{thm}\isamarkupfalse%
\ cz{\isacharunderscore}{\kern0pt}arm{\isacharunderscore}{\kern0pt}exI%
\isanewline%
}%
\SNIP{Hybrids-Paper-Statements:thm:cz-arm-exI+1-1}{%
\isa{\isaconst{fo{\isacharunderscore}{\kern0pt}struct{\isacharunderscore}{\kern0pt}ren}\ \isavar{W}\ \isavar{HS}\ \isavar{ent}\ \isavar{Dm}\ \isavar{Eq}\ \isavar{Qf}\ \isavar{Ep}\ \isavar{ehC}\ \isavar{etC}\ \isavar{E{\isadigit{0}}{\isachardot}{\kern0pt}{\isadigit{0}}}\ \isavar{Cn}\ \isavar{At}\ {\isasymLongrightarrow}\ {\isasymforall}\isabound{{\isasymDelta}}\ \isabound{k}{\isachardot}{\kern0pt}\ \isaconst{wfcW}\ \isavar{W}\ \isabound{{\isasymDelta}}\ {\isasymlongrightarrow}\ {\isacharparenleft}{\kern0pt}{\isasymforall}\isabound{{\isasymphi}}{\isachardot}{\kern0pt}\ \isavar{ent}\ \isavar{Gk}\ \isabound{{\isasymphi}}\ {\isasymlongrightarrow}\ \isavar{ent}\ \isabound{{\isasymDelta}}\ \isabound{{\isasymphi}}{\isacharparenright}{\kern0pt}\ {\isasymlongrightarrow}\ \isaconst{wft}\ \isabound{k}\ {\isasymlongrightarrow}\ \isavar{ent}\ \isabound{{\isasymDelta}}\ {\isacharparenleft}{\kern0pt}\isabound{k}\ \isactrlbold N{\isacharparenright}{\kern0pt}\ {\isasymlongrightarrow}\ \isavar{ent}\ \isabound{{\isasymDelta}}\ {\isacharparenleft}{\kern0pt}\isaconst{rga{\isachardot}{\kern0pt}cmp}\ \isaconst{rga{\isachardot}{\kern0pt}cz{\isacharunderscore}{\kern0pt}exIIdx}\ \isactrlbold {\isasymcdot}\ \isaconst{rga{\isachardot}{\kern0pt}cpPair}\ {\isacharparenleft}{\kern0pt}\isaconst{rga{\isachardot}{\kern0pt}cpSnd}\ \isabound{k}{\isacharparenright}{\kern0pt}\ {\isacharparenleft}{\kern0pt}\isaconst{rga{\isachardot}{\kern0pt}cpFst}\ {\isacharparenleft}{\kern0pt}\isaconst{rga{\isachardot}{\kern0pt}cpFst}\ \isabound{k}{\isacharparenright}{\kern0pt}{\isacharparenright}{\kern0pt}\ \isactrlbold {\isasymcdot}\ \isaconst{rga{\isachardot}{\kern0pt}cpSnd}\ {\isacharparenleft}{\kern0pt}\isaconst{rga{\isachardot}{\kern0pt}cpFst}\ \isabound{k}{\isacharparenright}{\kern0pt}\ \isactrlbold {\isasymnoteq}\ \isactrlbold {\isadigit{0}}{\isacharparenright}{\kern0pt}\ {\isasymlongrightarrow}\ \isavar{ent}\ \isabound{{\isasymDelta}}\ {\isacharparenleft}{\kern0pt}\isaconst{rga{\isachardot}{\kern0pt}ndAllT}\ {\isacharparenleft}{\kern0pt}\isaconst{fo{\isacharunderscore}{\kern0pt}struct{\isachardot}{\kern0pt}cz{\isacharunderscore}{\kern0pt}NT}\ \isavar{Qf}\ \isavar{Ep}\ \isavar{At}{\isacharparenright}{\kern0pt}\ {\isacharparenleft}{\kern0pt}\isaconst{rga{\isachardot}{\kern0pt}cpSnd}\ \isabound{k}{\isacharparenright}{\kern0pt}{\isacharparenright}{\kern0pt}\ {\isasymlongrightarrow}\ \isavar{ent}\ \isabound{{\isasymDelta}}\ {\isacharparenleft}{\kern0pt}\isaconst{rga{\isachardot}{\kern0pt}cmp}\ {\isacharparenleft}{\kern0pt}\isaconst{rga{\isachardot}{\kern0pt}validChkD}\ \isavar{Dt}{\isacharparenright}{\kern0pt}\ \isactrlbold {\isasymcdot}\ {\isacharparenleft}{\kern0pt}\isactrlbold S\ \isabound{k}{\isacharparenright}{\kern0pt}\ \isactrlbold {\isasymcdot}\ {\isacharparenleft}{\kern0pt}\isactrlbold S\ \isabound{k}{\isacharparenright}{\kern0pt}\ \isactrlbold {\isacharequal}{\kern0pt}\ \isactrlbold n\isaconst{Suc}\ {\isadigit{0}}{\isacharparenright}{\kern0pt}\ {\isasymlongrightarrow}\ \isavar{ent}\ \isabound{{\isasymDelta}}\ {\isacharparenleft}{\kern0pt}\isaconst{fo{\isacharunderscore}{\kern0pt}struct{\isachardot}{\kern0pt}cz{\isacharunderscore}{\kern0pt}NT}\ \isavar{Qf}\ \isavar{Ep}\ \isavar{At}\ \isactrlbold {\isasymcdot}\ \isaconst{rga{\isachardot}{\kern0pt}cpFst}\ \isabound{k}{\isacharparenright}{\kern0pt}}%
}%
\SNIP{Hybrids-Paper-Statements:thm:cz-arm-ren+1-0}{%
\isakeywordONE{thm}\isamarkupfalse%
\ cz{\isacharunderscore}{\kern0pt}arm{\isacharunderscore}{\kern0pt}ren%
\isanewline%
}%
\SNIP{Hybrids-Paper-Statements:thm:cz-arm-ren+1-1}{%
\isa{\isaconst{fo{\isacharunderscore}{\kern0pt}struct{\isacharunderscore}{\kern0pt}ren}\ \isavar{W}\ \isavar{HS}\ \isavar{ent}\ \isavar{Dm}\ \isavar{Eq}\ \isavar{Qf}\ \isavar{Ep}\ \isavar{ehC}\ \isavar{etC}\ \isavar{E{\isadigit{0}}{\isachardot}{\kern0pt}{\isadigit{0}}}\ \isavar{Cn}\ \isavar{At}\ {\isasymLongrightarrow}\ {\isasymforall}\isabound{{\isasymDelta}}\ \isabound{k}{\isachardot}{\kern0pt}\ \isaconst{wfcW}\ \isavar{W}\ \isabound{{\isasymDelta}}\ {\isasymlongrightarrow}\ {\isacharparenleft}{\kern0pt}{\isasymforall}\isabound{{\isasymphi}}{\isachardot}{\kern0pt}\ \isavar{ent}\ \isavar{Gk}\ \isabound{{\isasymphi}}\ {\isasymlongrightarrow}\ \isavar{ent}\ \isabound{{\isasymDelta}}\ \isabound{{\isasymphi}}{\isacharparenright}{\kern0pt}\ {\isasymlongrightarrow}\ \isaconst{wft}\ \isabound{k}\ {\isasymlongrightarrow}\ \isavar{ent}\ \isabound{{\isasymDelta}}\ {\isacharparenleft}{\kern0pt}\isabound{k}\ \isactrlbold N{\isacharparenright}{\kern0pt}\ {\isasymlongrightarrow}\ \isavar{ent}\ \isabound{{\isasymDelta}}\ {\isacharparenleft}{\kern0pt}\isaconst{rga{\isachardot}{\kern0pt}cmp}\ \isaconst{rga{\isachardot}{\kern0pt}cz{\isacharunderscore}{\kern0pt}renIdx}\ \isactrlbold {\isasymcdot}\ \isaconst{rga{\isachardot}{\kern0pt}cpPair}\ {\isacharparenleft}{\kern0pt}\isaconst{rga{\isachardot}{\kern0pt}cpSnd}\ \isabound{k}{\isacharparenright}{\kern0pt}\ {\isacharparenleft}{\kern0pt}\isaconst{rga{\isachardot}{\kern0pt}cpFst}\ {\isacharparenleft}{\kern0pt}\isaconst{rga{\isachardot}{\kern0pt}cpFst}\ \isabound{k}{\isacharparenright}{\kern0pt}{\isacharparenright}{\kern0pt}\ \isactrlbold {\isasymcdot}\ \isaconst{rga{\isachardot}{\kern0pt}cpSnd}\ {\isacharparenleft}{\kern0pt}\isaconst{rga{\isachardot}{\kern0pt}cpFst}\ \isabound{k}{\isacharparenright}{\kern0pt}\ \isactrlbold {\isasymnoteq}\ \isactrlbold {\isadigit{0}}{\isacharparenright}{\kern0pt}\ {\isasymlongrightarrow}\ \isavar{ent}\ \isabound{{\isasymDelta}}\ {\isacharparenleft}{\kern0pt}\isaconst{rga{\isachardot}{\kern0pt}ndAllT}\ {\isacharparenleft}{\kern0pt}\isaconst{fo{\isacharunderscore}{\kern0pt}struct{\isachardot}{\kern0pt}cz{\isacharunderscore}{\kern0pt}NT}\ \isavar{Qf}\ \isavar{Ep}\ \isavar{At}{\isacharparenright}{\kern0pt}\ {\isacharparenleft}{\kern0pt}\isaconst{rga{\isachardot}{\kern0pt}cpSnd}\ \isabound{k}{\isacharparenright}{\kern0pt}{\isacharparenright}{\kern0pt}\ {\isasymlongrightarrow}\ \isavar{ent}\ \isabound{{\isasymDelta}}\ {\isacharparenleft}{\kern0pt}\isaconst{rga{\isachardot}{\kern0pt}cmp}\ {\isacharparenleft}{\kern0pt}\isaconst{rga{\isachardot}{\kern0pt}validChkD}\ \isavar{Dt}{\isacharparenright}{\kern0pt}\ \isactrlbold {\isasymcdot}\ {\isacharparenleft}{\kern0pt}\isactrlbold S\ \isabound{k}{\isacharparenright}{\kern0pt}\ \isactrlbold {\isasymcdot}\ {\isacharparenleft}{\kern0pt}\isactrlbold S\ \isabound{k}{\isacharparenright}{\kern0pt}\ \isactrlbold {\isacharequal}{\kern0pt}\ \isactrlbold n\isaconst{Suc}\ {\isadigit{0}}{\isacharparenright}{\kern0pt}\ {\isasymlongrightarrow}\ \isavar{ent}\ \isabound{{\isasymDelta}}\ {\isacharparenleft}{\kern0pt}\isaconst{fo{\isacharunderscore}{\kern0pt}struct{\isachardot}{\kern0pt}cz{\isacharunderscore}{\kern0pt}NT}\ \isavar{Qf}\ \isavar{Ep}\ \isavar{At}\ \isactrlbold {\isasymcdot}\ \isaconst{rga{\isachardot}{\kern0pt}cpFst}\ \isabound{k}{\isacharparenright}{\kern0pt}}%
}%
\SNIP{Hybrids-Paper-Statements:context:cz-zfa+3-0}{%
\isakeywordONE{context}\isamarkupfalse%
\ cz{\isacharunderscore}{\kern0pt}zfa%
}%
\SNIP{Hybrids-Paper-Statements:thm:cz-arm-axAC+1-0}{%
\isakeywordONE{thm}\isamarkupfalse%
\ cz{\isacharunderscore}{\kern0pt}arm{\isacharunderscore}{\kern0pt}axAC%
\isanewline%
}%
\SNIP{Hybrids-Paper-Statements:thm:cz-arm-axAC+1-1}{%
\isa{\isaconst{cz{\isacharunderscore}{\kern0pt}zfa}\ \isavar{sS}\ \isavar{sEq}\ \isavar{sMem}\ \isavar{sAll}\ \isavar{W}\ \isavar{HS}\ \isavar{ent}\ \isavar{sPair}\ \isavar{sUni}\ \isavar{sSep}\ \isavar{sEmp}\ \isavar{sRep}\ \isavar{sPow}\ \isavar{sCh}\ {\isasymLongrightarrow}\ {\isasymforall}\isabound{{\isasymDelta}}\ \isabound{k}{\isachardot}{\kern0pt}\ \isaconst{wfcW}\ \isavar{W}\ \isabound{{\isasymDelta}}\ {\isasymlongrightarrow}\ {\isacharparenleft}{\kern0pt}{\isasymforall}\isabound{{\isasymphi}}{\isachardot}{\kern0pt}\ \isavar{ent}\ \isavar{Gk}\ \isabound{{\isasymphi}}\ {\isasymlongrightarrow}\ \isavar{ent}\ \isabound{{\isasymDelta}}\ \isabound{{\isasymphi}}{\isacharparenright}{\kern0pt}\ {\isasymlongrightarrow}\ \isaconst{wft}\ \isabound{k}\ {\isasymlongrightarrow}\ \isavar{ent}\ \isabound{{\isasymDelta}}\ {\isacharparenleft}{\kern0pt}\isabound{k}\ \isactrlbold N{\isacharparenright}{\kern0pt}\ {\isasymlongrightarrow}\ \isavar{ent}\ \isabound{{\isasymDelta}}\ {\isacharparenleft}{\kern0pt}\isaconst{rga{\isachardot}{\kern0pt}cmp}\ {\isacharparenleft}{\kern0pt}\isaconst{rga{\isachardot}{\kern0pt}cz{\isacharunderscore}{\kern0pt}axIdx}\ {\isacharparenleft}{\kern0pt}\isaconst{zf{\isacharunderscore}{\kern0pt}syntax{\isachardot}{\kern0pt}zf{\isacharunderscore}{\kern0pt}ac}\ {\isasymlbrace}\isaconst{roNot}{\isasymrbrace}\ {\isasymlbrace}\isaconst{roOr}{\isasymrbrace}\ {\isasymlbrace}\isaconst{roEq}{\isasymrbrace}\ {\isadigit{1}}{\isadigit{0}}\ {\isadigit{1}}{\isadigit{1}}{\isacharparenright}{\kern0pt}{\isacharparenright}{\kern0pt}\ \isactrlbold {\isasymcdot}\ \isaconst{rga{\isachardot}{\kern0pt}cpPair}\ {\isacharparenleft}{\kern0pt}\isaconst{rga{\isachardot}{\kern0pt}cpSnd}\ \isabound{k}{\isacharparenright}{\kern0pt}\ {\isacharparenleft}{\kern0pt}\isaconst{rga{\isachardot}{\kern0pt}cpFst}\ {\isacharparenleft}{\kern0pt}\isaconst{rga{\isachardot}{\kern0pt}cpFst}\ \isabound{k}{\isacharparenright}{\kern0pt}{\isacharparenright}{\kern0pt}\ \isactrlbold {\isasymcdot}\ \isaconst{rga{\isachardot}{\kern0pt}cpSnd}\ {\isacharparenleft}{\kern0pt}\isaconst{rga{\isachardot}{\kern0pt}cpFst}\ \isabound{k}{\isacharparenright}{\kern0pt}\ \isactrlbold {\isasymnoteq}\ \isactrlbold {\isadigit{0}}{\isacharparenright}{\kern0pt}\ {\isasymlongrightarrow}\ \isavar{ent}\ \isabound{{\isasymDelta}}\ {\isacharparenleft}{\kern0pt}\isaconst{rga{\isachardot}{\kern0pt}ndAllT}\ {\isacharparenleft}{\kern0pt}\isaconst{fo{\isacharunderscore}{\kern0pt}struct{\isachardot}{\kern0pt}cz{\isacharunderscore}{\kern0pt}NT}\ \isavar{sAll}\ {\isacharparenleft}{\kern0pt}{\isasymlambda}\isabound{x}\ \isabound{e}{\isachardot}{\kern0pt}\ \isavar{sPair}\ {\isacharparenleft}{\kern0pt}\isavar{sPair}\ \isabound{x}\ \isabound{x}{\isacharparenright}{\kern0pt}\ {\isacharparenleft}{\kern0pt}\isavar{sPair}\ \isabound{x}\ \isabound{e}{\isacharparenright}{\kern0pt}{\isacharparenright}{\kern0pt}\ {\isacharparenleft}{\kern0pt}\isaconst{kur{\isacharunderscore}{\kern0pt}fo{\isachardot}{\kern0pt}zsx{\isacharunderscore}{\kern0pt}At}\ \isavar{sEq}\ \isavar{sMem}\ \isavar{sAll}\ \isavar{sPair}\ \isavar{sUni}\ \isavar{sSep}\ \isavar{sEmp}\ \isavar{sRep}{\isacharparenright}{\kern0pt}{\isacharparenright}{\kern0pt}\ {\isacharparenleft}{\kern0pt}\isaconst{rga{\isachardot}{\kern0pt}cpSnd}\ \isabound{k}{\isacharparenright}{\kern0pt}{\isacharparenright}{\kern0pt}\ {\isasymlongrightarrow}\ \isavar{ent}\ \isabound{{\isasymDelta}}\ {\isacharparenleft}{\kern0pt}\isaconst{rga{\isachardot}{\kern0pt}cmp}\ {\isacharparenleft}{\kern0pt}\isaconst{rga{\isachardot}{\kern0pt}validChkD}\ \isavar{Dt}{\isacharparenright}{\kern0pt}\ \isactrlbold {\isasymcdot}\ {\isacharparenleft}{\kern0pt}\isactrlbold S\ \isabound{k}{\isacharparenright}{\kern0pt}\ \isactrlbold {\isasymcdot}\ {\isacharparenleft}{\kern0pt}\isactrlbold S\ \isabound{k}{\isacharparenright}{\kern0pt}\ \isactrlbold {\isacharequal}{\kern0pt}\ \isactrlbold n\isaconst{Suc}\ {\isadigit{0}}{\isacharparenright}{\kern0pt}\ {\isasymlongrightarrow}\ \isavar{ent}\ \isabound{{\isasymDelta}}\ {\isacharparenleft}{\kern0pt}\isaconst{fo{\isacharunderscore}{\kern0pt}struct{\isachardot}{\kern0pt}cz{\isacharunderscore}{\kern0pt}NT}\ \isavar{sAll}\ {\isacharparenleft}{\kern0pt}{\isasymlambda}\isabound{x}\ \isabound{e}{\isachardot}{\kern0pt}\ \isavar{sPair}\ {\isacharparenleft}{\kern0pt}\isavar{sPair}\ \isabound{x}\ \isabound{x}{\isacharparenright}{\kern0pt}\ {\isacharparenleft}{\kern0pt}\isavar{sPair}\ \isabound{x}\ \isabound{e}{\isacharparenright}{\kern0pt}{\isacharparenright}{\kern0pt}\ {\isacharparenleft}{\kern0pt}\isaconst{kur{\isacharunderscore}{\kern0pt}fo{\isachardot}{\kern0pt}zsx{\isacharunderscore}{\kern0pt}At}\ \isavar{sEq}\ \isavar{sMem}\ \isavar{sAll}\ \isavar{sPair}\ \isavar{sUni}\ \isavar{sSep}\ \isavar{sEmp}\ \isavar{sRep}{\isacharparenright}{\kern0pt}\ \isactrlbold {\isasymcdot}\ \isaconst{rga{\isachardot}{\kern0pt}cpFst}\ \isabound{k}{\isacharparenright}{\kern0pt}}%
}%
\SNIP{Hybrids-Paper-Statements:thm:cz-arm-axExt+1-0}{%
\isakeywordONE{thm}\isamarkupfalse%
\ cz{\isacharunderscore}{\kern0pt}arm{\isacharunderscore}{\kern0pt}axExt%
\isanewline%
}%
\SNIP{Hybrids-Paper-Statements:thm:cz-arm-axExt+1-1}{%
\isa{\isaconst{cz{\isacharunderscore}{\kern0pt}zfa}\ \isavar{sS}\ \isavar{sEq}\ \isavar{sMem}\ \isavar{sAll}\ \isavar{W}\ \isavar{HS}\ \isavar{ent}\ \isavar{sPair}\ \isavar{sUni}\ \isavar{sSep}\ \isavar{sEmp}\ \isavar{sRep}\ \isavar{sPow}\ \isavar{sCh}\ {\isasymLongrightarrow}\ {\isasymforall}\isabound{{\isasymDelta}}\ \isabound{k}{\isachardot}{\kern0pt}\ \isaconst{wfcW}\ \isavar{W}\ \isabound{{\isasymDelta}}\ {\isasymlongrightarrow}\ {\isacharparenleft}{\kern0pt}{\isasymforall}\isabound{{\isasymphi}}{\isachardot}{\kern0pt}\ \isavar{ent}\ \isavar{Gk}\ \isabound{{\isasymphi}}\ {\isasymlongrightarrow}\ \isavar{ent}\ \isabound{{\isasymDelta}}\ \isabound{{\isasymphi}}{\isacharparenright}{\kern0pt}\ {\isasymlongrightarrow}\ \isaconst{wft}\ \isabound{k}\ {\isasymlongrightarrow}\ \isavar{ent}\ \isabound{{\isasymDelta}}\ {\isacharparenleft}{\kern0pt}\isabound{k}\ \isactrlbold N{\isacharparenright}{\kern0pt}\ {\isasymlongrightarrow}\ \isavar{ent}\ \isabound{{\isasymDelta}}\ {\isacharparenleft}{\kern0pt}\isaconst{rga{\isachardot}{\kern0pt}cmp}\ {\isacharparenleft}{\kern0pt}\isaconst{rga{\isachardot}{\kern0pt}cz{\isacharunderscore}{\kern0pt}axIdx}\ {\isacharparenleft}{\kern0pt}\isaconst{zf{\isacharunderscore}{\kern0pt}syntax{\isachardot}{\kern0pt}zf{\isacharunderscore}{\kern0pt}ext}\ {\isasymlbrace}\isaconst{roNot}{\isasymrbrace}\ {\isasymlbrace}\isaconst{roOr}{\isasymrbrace}\ {\isasymlbrace}\isaconst{roEq}{\isasymrbrace}\ {\isadigit{1}}{\isadigit{0}}\ {\isadigit{1}}{\isadigit{1}}{\isacharparenright}{\kern0pt}{\isacharparenright}{\kern0pt}\ \isactrlbold {\isasymcdot}\ \isaconst{rga{\isachardot}{\kern0pt}cpPair}\ {\isacharparenleft}{\kern0pt}\isaconst{rga{\isachardot}{\kern0pt}cpSnd}\ \isabound{k}{\isacharparenright}{\kern0pt}\ {\isacharparenleft}{\kern0pt}\isaconst{rga{\isachardot}{\kern0pt}cpFst}\ {\isacharparenleft}{\kern0pt}\isaconst{rga{\isachardot}{\kern0pt}cpFst}\ \isabound{k}{\isacharparenright}{\kern0pt}{\isacharparenright}{\kern0pt}\ \isactrlbold {\isasymcdot}\ \isaconst{rga{\isachardot}{\kern0pt}cpSnd}\ {\isacharparenleft}{\kern0pt}\isaconst{rga{\isachardot}{\kern0pt}cpFst}\ \isabound{k}{\isacharparenright}{\kern0pt}\ \isactrlbold {\isasymnoteq}\ \isactrlbold {\isadigit{0}}{\isacharparenright}{\kern0pt}\ {\isasymlongrightarrow}\ \isavar{ent}\ \isabound{{\isasymDelta}}\ {\isacharparenleft}{\kern0pt}\isaconst{rga{\isachardot}{\kern0pt}ndAllT}\ {\isacharparenleft}{\kern0pt}\isaconst{fo{\isacharunderscore}{\kern0pt}struct{\isachardot}{\kern0pt}cz{\isacharunderscore}{\kern0pt}NT}\ \isavar{sAll}\ {\isacharparenleft}{\kern0pt}{\isasymlambda}\isabound{x}\ \isabound{e}{\isachardot}{\kern0pt}\ \isavar{sPair}\ {\isacharparenleft}{\kern0pt}\isavar{sPair}\ \isabound{x}\ \isabound{x}{\isacharparenright}{\kern0pt}\ {\isacharparenleft}{\kern0pt}\isavar{sPair}\ \isabound{x}\ \isabound{e}{\isacharparenright}{\kern0pt}{\isacharparenright}{\kern0pt}\ {\isacharparenleft}{\kern0pt}\isaconst{kur{\isacharunderscore}{\kern0pt}fo{\isachardot}{\kern0pt}zsx{\isacharunderscore}{\kern0pt}At}\ \isavar{sEq}\ \isavar{sMem}\ \isavar{sAll}\ \isavar{sPair}\ \isavar{sUni}\ \isavar{sSep}\ \isavar{sEmp}\ \isavar{sRep}{\isacharparenright}{\kern0pt}{\isacharparenright}{\kern0pt}\ {\isacharparenleft}{\kern0pt}\isaconst{rga{\isachardot}{\kern0pt}cpSnd}\ \isabound{k}{\isacharparenright}{\kern0pt}{\isacharparenright}{\kern0pt}\ {\isasymlongrightarrow}\ \isavar{ent}\ \isabound{{\isasymDelta}}\ {\isacharparenleft}{\kern0pt}\isaconst{rga{\isachardot}{\kern0pt}cmp}\ {\isacharparenleft}{\kern0pt}\isaconst{rga{\isachardot}{\kern0pt}validChkD}\ \isavar{Dt}{\isacharparenright}{\kern0pt}\ \isactrlbold {\isasymcdot}\ {\isacharparenleft}{\kern0pt}\isactrlbold S\ \isabound{k}{\isacharparenright}{\kern0pt}\ \isactrlbold {\isasymcdot}\ {\isacharparenleft}{\kern0pt}\isactrlbold S\ \isabound{k}{\isacharparenright}{\kern0pt}\ \isactrlbold {\isacharequal}{\kern0pt}\ \isactrlbold n\isaconst{Suc}\ {\isadigit{0}}{\isacharparenright}{\kern0pt}\ {\isasymlongrightarrow}\ \isavar{ent}\ \isabound{{\isasymDelta}}\ {\isacharparenleft}{\kern0pt}\isaconst{fo{\isacharunderscore}{\kern0pt}struct{\isachardot}{\kern0pt}cz{\isacharunderscore}{\kern0pt}NT}\ \isavar{sAll}\ {\isacharparenleft}{\kern0pt}{\isasymlambda}\isabound{x}\ \isabound{e}{\isachardot}{\kern0pt}\ \isavar{sPair}\ {\isacharparenleft}{\kern0pt}\isavar{sPair}\ \isabound{x}\ \isabound{x}{\isacharparenright}{\kern0pt}\ {\isacharparenleft}{\kern0pt}\isavar{sPair}\ \isabound{x}\ \isabound{e}{\isacharparenright}{\kern0pt}{\isacharparenright}{\kern0pt}\ {\isacharparenleft}{\kern0pt}\isaconst{kur{\isacharunderscore}{\kern0pt}fo{\isachardot}{\kern0pt}zsx{\isacharunderscore}{\kern0pt}At}\ \isavar{sEq}\ \isavar{sMem}\ \isavar{sAll}\ \isavar{sPair}\ \isavar{sUni}\ \isavar{sSep}\ \isavar{sEmp}\ \isavar{sRep}{\isacharparenright}{\kern0pt}\ \isactrlbold {\isasymcdot}\ \isaconst{rga{\isachardot}{\kern0pt}cpFst}\ \isabound{k}{\isacharparenright}{\kern0pt}}%
}%
\SNIP{Hybrids-Paper-Statements:thm:cz-arm-axFound+1-0}{%
\isakeywordONE{thm}\isamarkupfalse%
\ cz{\isacharunderscore}{\kern0pt}arm{\isacharunderscore}{\kern0pt}axFound%
\isanewline%
}%
\SNIP{Hybrids-Paper-Statements:thm:cz-arm-axFound+1-1}{%
\isa{\isaconst{cz{\isacharunderscore}{\kern0pt}zfa}\ \isavar{sS}\ \isavar{sEq}\ \isavar{sMem}\ \isavar{sAll}\ \isavar{W}\ \isavar{HS}\ \isavar{ent}\ \isavar{sPair}\ \isavar{sUni}\ \isavar{sSep}\ \isavar{sEmp}\ \isavar{sRep}\ \isavar{sPow}\ \isavar{sCh}\ {\isasymLongrightarrow}\ {\isasymforall}\isabound{{\isasymDelta}}\ \isabound{k}{\isachardot}{\kern0pt}\ \isaconst{wfcW}\ \isavar{W}\ \isabound{{\isasymDelta}}\ {\isasymlongrightarrow}\ {\isacharparenleft}{\kern0pt}{\isasymforall}\isabound{{\isasymphi}}{\isachardot}{\kern0pt}\ \isavar{ent}\ \isavar{Gk}\ \isabound{{\isasymphi}}\ {\isasymlongrightarrow}\ \isavar{ent}\ \isabound{{\isasymDelta}}\ \isabound{{\isasymphi}}{\isacharparenright}{\kern0pt}\ {\isasymlongrightarrow}\ \isaconst{wft}\ \isabound{k}\ {\isasymlongrightarrow}\ \isavar{ent}\ \isabound{{\isasymDelta}}\ {\isacharparenleft}{\kern0pt}\isabound{k}\ \isactrlbold N{\isacharparenright}{\kern0pt}\ {\isasymlongrightarrow}\ \isavar{ent}\ \isabound{{\isasymDelta}}\ {\isacharparenleft}{\kern0pt}\isaconst{rga{\isachardot}{\kern0pt}cmp}\ {\isacharparenleft}{\kern0pt}\isaconst{rga{\isachardot}{\kern0pt}cz{\isacharunderscore}{\kern0pt}axIdx}\ {\isacharparenleft}{\kern0pt}\isaconst{zf{\isacharunderscore}{\kern0pt}syntax{\isachardot}{\kern0pt}zf{\isacharunderscore}{\kern0pt}found}\ {\isasymlbrace}\isaconst{roNot}{\isasymrbrace}\ {\isasymlbrace}\isaconst{roOr}{\isasymrbrace}\ {\isadigit{1}}{\isadigit{0}}\ {\isadigit{1}}{\isadigit{1}}{\isacharparenright}{\kern0pt}{\isacharparenright}{\kern0pt}\ \isactrlbold {\isasymcdot}\ \isaconst{rga{\isachardot}{\kern0pt}cpPair}\ {\isacharparenleft}{\kern0pt}\isaconst{rga{\isachardot}{\kern0pt}cpSnd}\ \isabound{k}{\isacharparenright}{\kern0pt}\ {\isacharparenleft}{\kern0pt}\isaconst{rga{\isachardot}{\kern0pt}cpFst}\ {\isacharparenleft}{\kern0pt}\isaconst{rga{\isachardot}{\kern0pt}cpFst}\ \isabound{k}{\isacharparenright}{\kern0pt}{\isacharparenright}{\kern0pt}\ \isactrlbold {\isasymcdot}\ \isaconst{rga{\isachardot}{\kern0pt}cpSnd}\ {\isacharparenleft}{\kern0pt}\isaconst{rga{\isachardot}{\kern0pt}cpFst}\ \isabound{k}{\isacharparenright}{\kern0pt}\ \isactrlbold {\isasymnoteq}\ \isactrlbold {\isadigit{0}}{\isacharparenright}{\kern0pt}\ {\isasymlongrightarrow}\ \isavar{ent}\ \isabound{{\isasymDelta}}\ {\isacharparenleft}{\kern0pt}\isaconst{rga{\isachardot}{\kern0pt}ndAllT}\ {\isacharparenleft}{\kern0pt}\isaconst{fo{\isacharunderscore}{\kern0pt}struct{\isachardot}{\kern0pt}cz{\isacharunderscore}{\kern0pt}NT}\ \isavar{sAll}\ {\isacharparenleft}{\kern0pt}{\isasymlambda}\isabound{x}\ \isabound{e}{\isachardot}{\kern0pt}\ \isavar{sPair}\ {\isacharparenleft}{\kern0pt}\isavar{sPair}\ \isabound{x}\ \isabound{x}{\isacharparenright}{\kern0pt}\ {\isacharparenleft}{\kern0pt}\isavar{sPair}\ \isabound{x}\ \isabound{e}{\isacharparenright}{\kern0pt}{\isacharparenright}{\kern0pt}\ {\isacharparenleft}{\kern0pt}\isaconst{kur{\isacharunderscore}{\kern0pt}fo{\isachardot}{\kern0pt}zsx{\isacharunderscore}{\kern0pt}At}\ \isavar{sEq}\ \isavar{sMem}\ \isavar{sAll}\ \isavar{sPair}\ \isavar{sUni}\ \isavar{sSep}\ \isavar{sEmp}\ \isavar{sRep}{\isacharparenright}{\kern0pt}{\isacharparenright}{\kern0pt}\ {\isacharparenleft}{\kern0pt}\isaconst{rga{\isachardot}{\kern0pt}cpSnd}\ \isabound{k}{\isacharparenright}{\kern0pt}{\isacharparenright}{\kern0pt}\ {\isasymlongrightarrow}\ \isavar{ent}\ \isabound{{\isasymDelta}}\ {\isacharparenleft}{\kern0pt}\isaconst{rga{\isachardot}{\kern0pt}cmp}\ {\isacharparenleft}{\kern0pt}\isaconst{rga{\isachardot}{\kern0pt}validChkD}\ \isavar{Dt}{\isacharparenright}{\kern0pt}\ \isactrlbold {\isasymcdot}\ {\isacharparenleft}{\kern0pt}\isactrlbold S\ \isabound{k}{\isacharparenright}{\kern0pt}\ \isactrlbold {\isasymcdot}\ {\isacharparenleft}{\kern0pt}\isactrlbold S\ \isabound{k}{\isacharparenright}{\kern0pt}\ \isactrlbold {\isacharequal}{\kern0pt}\ \isactrlbold n\isaconst{Suc}\ {\isadigit{0}}{\isacharparenright}{\kern0pt}\ {\isasymlongrightarrow}\ \isavar{ent}\ \isabound{{\isasymDelta}}\ {\isacharparenleft}{\kern0pt}\isaconst{fo{\isacharunderscore}{\kern0pt}struct{\isachardot}{\kern0pt}cz{\isacharunderscore}{\kern0pt}NT}\ \isavar{sAll}\ {\isacharparenleft}{\kern0pt}{\isasymlambda}\isabound{x}\ \isabound{e}{\isachardot}{\kern0pt}\ \isavar{sPair}\ {\isacharparenleft}{\kern0pt}\isavar{sPair}\ \isabound{x}\ \isabound{x}{\isacharparenright}{\kern0pt}\ {\isacharparenleft}{\kern0pt}\isavar{sPair}\ \isabound{x}\ \isabound{e}{\isacharparenright}{\kern0pt}{\isacharparenright}{\kern0pt}\ {\isacharparenleft}{\kern0pt}\isaconst{kur{\isacharunderscore}{\kern0pt}fo{\isachardot}{\kern0pt}zsx{\isacharunderscore}{\kern0pt}At}\ \isavar{sEq}\ \isavar{sMem}\ \isavar{sAll}\ \isavar{sPair}\ \isavar{sUni}\ \isavar{sSep}\ \isavar{sEmp}\ \isavar{sRep}{\isacharparenright}{\kern0pt}\ \isactrlbold {\isasymcdot}\ \isaconst{rga{\isachardot}{\kern0pt}cpFst}\ \isabound{k}{\isacharparenright}{\kern0pt}}%
}%
\SNIP{Hybrids-Paper-Statements:thm:cz-arm-axPair+1-0}{%
\isakeywordONE{thm}\isamarkupfalse%
\ cz{\isacharunderscore}{\kern0pt}arm{\isacharunderscore}{\kern0pt}axPair%
\isanewline%
}%
\SNIP{Hybrids-Paper-Statements:thm:cz-arm-axPair+1-1}{%
\isa{\isaconst{cz{\isacharunderscore}{\kern0pt}zfa}\ \isavar{sS}\ \isavar{sEq}\ \isavar{sMem}\ \isavar{sAll}\ \isavar{W}\ \isavar{HS}\ \isavar{ent}\ \isavar{sPair}\ \isavar{sUni}\ \isavar{sSep}\ \isavar{sEmp}\ \isavar{sRep}\ \isavar{sPow}\ \isavar{sCh}\ {\isasymLongrightarrow}\ {\isasymforall}\isabound{{\isasymDelta}}\ \isabound{k}{\isachardot}{\kern0pt}\ \isaconst{wfcW}\ \isavar{W}\ \isabound{{\isasymDelta}}\ {\isasymlongrightarrow}\ {\isacharparenleft}{\kern0pt}{\isasymforall}\isabound{{\isasymphi}}{\isachardot}{\kern0pt}\ \isavar{ent}\ \isavar{Gk}\ \isabound{{\isasymphi}}\ {\isasymlongrightarrow}\ \isavar{ent}\ \isabound{{\isasymDelta}}\ \isabound{{\isasymphi}}{\isacharparenright}{\kern0pt}\ {\isasymlongrightarrow}\ \isaconst{wft}\ \isabound{k}\ {\isasymlongrightarrow}\ \isavar{ent}\ \isabound{{\isasymDelta}}\ {\isacharparenleft}{\kern0pt}\isabound{k}\ \isactrlbold N{\isacharparenright}{\kern0pt}\ {\isasymlongrightarrow}\ \isavar{ent}\ \isabound{{\isasymDelta}}\ {\isacharparenleft}{\kern0pt}\isaconst{rga{\isachardot}{\kern0pt}cmp}\ {\isacharparenleft}{\kern0pt}\isaconst{rga{\isachardot}{\kern0pt}cz{\isacharunderscore}{\kern0pt}axIdx}\ {\isacharparenleft}{\kern0pt}\isaconst{zf{\isacharunderscore}{\kern0pt}syntax{\isachardot}{\kern0pt}zf{\isacharunderscore}{\kern0pt}pair}\ {\isasymlbrace}\isaconst{roNot}{\isasymrbrace}\ {\isasymlbrace}\isaconst{roOr}{\isasymrbrace}\ {\isasymlbrace}\isaconst{roEq}{\isasymrbrace}\ {\isadigit{1}}{\isadigit{0}}\ {\isadigit{1}}{\isadigit{1}}{\isacharparenright}{\kern0pt}{\isacharparenright}{\kern0pt}\ \isactrlbold {\isasymcdot}\ \isaconst{rga{\isachardot}{\kern0pt}cpPair}\ {\isacharparenleft}{\kern0pt}\isaconst{rga{\isachardot}{\kern0pt}cpSnd}\ \isabound{k}{\isacharparenright}{\kern0pt}\ {\isacharparenleft}{\kern0pt}\isaconst{rga{\isachardot}{\kern0pt}cpFst}\ {\isacharparenleft}{\kern0pt}\isaconst{rga{\isachardot}{\kern0pt}cpFst}\ \isabound{k}{\isacharparenright}{\kern0pt}{\isacharparenright}{\kern0pt}\ \isactrlbold {\isasymcdot}\ \isaconst{rga{\isachardot}{\kern0pt}cpSnd}\ {\isacharparenleft}{\kern0pt}\isaconst{rga{\isachardot}{\kern0pt}cpFst}\ \isabound{k}{\isacharparenright}{\kern0pt}\ \isactrlbold {\isasymnoteq}\ \isactrlbold {\isadigit{0}}{\isacharparenright}{\kern0pt}\ {\isasymlongrightarrow}\ \isavar{ent}\ \isabound{{\isasymDelta}}\ {\isacharparenleft}{\kern0pt}\isaconst{rga{\isachardot}{\kern0pt}ndAllT}\ {\isacharparenleft}{\kern0pt}\isaconst{fo{\isacharunderscore}{\kern0pt}struct{\isachardot}{\kern0pt}cz{\isacharunderscore}{\kern0pt}NT}\ \isavar{sAll}\ {\isacharparenleft}{\kern0pt}{\isasymlambda}\isabound{x}\ \isabound{e}{\isachardot}{\kern0pt}\ \isavar{sPair}\ {\isacharparenleft}{\kern0pt}\isavar{sPair}\ \isabound{x}\ \isabound{x}{\isacharparenright}{\kern0pt}\ {\isacharparenleft}{\kern0pt}\isavar{sPair}\ \isabound{x}\ \isabound{e}{\isacharparenright}{\kern0pt}{\isacharparenright}{\kern0pt}\ {\isacharparenleft}{\kern0pt}\isaconst{kur{\isacharunderscore}{\kern0pt}fo{\isachardot}{\kern0pt}zsx{\isacharunderscore}{\kern0pt}At}\ \isavar{sEq}\ \isavar{sMem}\ \isavar{sAll}\ \isavar{sPair}\ \isavar{sUni}\ \isavar{sSep}\ \isavar{sEmp}\ \isavar{sRep}{\isacharparenright}{\kern0pt}{\isacharparenright}{\kern0pt}\ {\isacharparenleft}{\kern0pt}\isaconst{rga{\isachardot}{\kern0pt}cpSnd}\ \isabound{k}{\isacharparenright}{\kern0pt}{\isacharparenright}{\kern0pt}\ {\isasymlongrightarrow}\ \isavar{ent}\ \isabound{{\isasymDelta}}\ {\isacharparenleft}{\kern0pt}\isaconst{rga{\isachardot}{\kern0pt}cmp}\ {\isacharparenleft}{\kern0pt}\isaconst{rga{\isachardot}{\kern0pt}validChkD}\ \isavar{Dt}{\isacharparenright}{\kern0pt}\ \isactrlbold {\isasymcdot}\ {\isacharparenleft}{\kern0pt}\isactrlbold S\ \isabound{k}{\isacharparenright}{\kern0pt}\ \isactrlbold {\isasymcdot}\ {\isacharparenleft}{\kern0pt}\isactrlbold S\ \isabound{k}{\isacharparenright}{\kern0pt}\ \isactrlbold {\isacharequal}{\kern0pt}\ \isactrlbold n\isaconst{Suc}\ {\isadigit{0}}{\isacharparenright}{\kern0pt}\ {\isasymlongrightarrow}\ \isavar{ent}\ \isabound{{\isasymDelta}}\ {\isacharparenleft}{\kern0pt}\isaconst{fo{\isacharunderscore}{\kern0pt}struct{\isachardot}{\kern0pt}cz{\isacharunderscore}{\kern0pt}NT}\ \isavar{sAll}\ {\isacharparenleft}{\kern0pt}{\isasymlambda}\isabound{x}\ \isabound{e}{\isachardot}{\kern0pt}\ \isavar{sPair}\ {\isacharparenleft}{\kern0pt}\isavar{sPair}\ \isabound{x}\ \isabound{x}{\isacharparenright}{\kern0pt}\ {\isacharparenleft}{\kern0pt}\isavar{sPair}\ \isabound{x}\ \isabound{e}{\isacharparenright}{\kern0pt}{\isacharparenright}{\kern0pt}\ {\isacharparenleft}{\kern0pt}\isaconst{kur{\isacharunderscore}{\kern0pt}fo{\isachardot}{\kern0pt}zsx{\isacharunderscore}{\kern0pt}At}\ \isavar{sEq}\ \isavar{sMem}\ \isavar{sAll}\ \isavar{sPair}\ \isavar{sUni}\ \isavar{sSep}\ \isavar{sEmp}\ \isavar{sRep}{\isacharparenright}{\kern0pt}\ \isactrlbold {\isasymcdot}\ \isaconst{rga{\isachardot}{\kern0pt}cpFst}\ \isabound{k}{\isacharparenright}{\kern0pt}}%
}%
\SNIP{Hybrids-Paper-Statements:thm:cz-arm-axPow+1-0}{%
\isakeywordONE{thm}\isamarkupfalse%
\ cz{\isacharunderscore}{\kern0pt}arm{\isacharunderscore}{\kern0pt}axPow%
\isanewline%
}%
\SNIP{Hybrids-Paper-Statements:thm:cz-arm-axPow+1-1}{%
\isa{\isaconst{cz{\isacharunderscore}{\kern0pt}zfa}\ \isavar{sS}\ \isavar{sEq}\ \isavar{sMem}\ \isavar{sAll}\ \isavar{W}\ \isavar{HS}\ \isavar{ent}\ \isavar{sPair}\ \isavar{sUni}\ \isavar{sSep}\ \isavar{sEmp}\ \isavar{sRep}\ \isavar{sPow}\ \isavar{sCh}\ {\isasymLongrightarrow}\ {\isasymforall}\isabound{{\isasymDelta}}\ \isabound{k}{\isachardot}{\kern0pt}\ \isaconst{wfcW}\ \isavar{W}\ \isabound{{\isasymDelta}}\ {\isasymlongrightarrow}\ {\isacharparenleft}{\kern0pt}{\isasymforall}\isabound{{\isasymphi}}{\isachardot}{\kern0pt}\ \isavar{ent}\ \isavar{Gk}\ \isabound{{\isasymphi}}\ {\isasymlongrightarrow}\ \isavar{ent}\ \isabound{{\isasymDelta}}\ \isabound{{\isasymphi}}{\isacharparenright}{\kern0pt}\ {\isasymlongrightarrow}\ \isaconst{wft}\ \isabound{k}\ {\isasymlongrightarrow}\ \isavar{ent}\ \isabound{{\isasymDelta}}\ {\isacharparenleft}{\kern0pt}\isabound{k}\ \isactrlbold N{\isacharparenright}{\kern0pt}\ {\isasymlongrightarrow}\ \isavar{ent}\ \isabound{{\isasymDelta}}\ {\isacharparenleft}{\kern0pt}\isaconst{rga{\isachardot}{\kern0pt}cmp}\ {\isacharparenleft}{\kern0pt}\isaconst{rga{\isachardot}{\kern0pt}cz{\isacharunderscore}{\kern0pt}axIdx}\ {\isacharparenleft}{\kern0pt}\isaconst{zf{\isacharunderscore}{\kern0pt}syntax{\isachardot}{\kern0pt}zf{\isacharunderscore}{\kern0pt}pow}\ {\isasymlbrace}\isaconst{roNot}{\isasymrbrace}\ {\isasymlbrace}\isaconst{roOr}{\isasymrbrace}\ {\isadigit{1}}{\isadigit{0}}\ {\isadigit{1}}{\isadigit{1}}{\isacharparenright}{\kern0pt}{\isacharparenright}{\kern0pt}\ \isactrlbold {\isasymcdot}\ \isaconst{rga{\isachardot}{\kern0pt}cpPair}\ {\isacharparenleft}{\kern0pt}\isaconst{rga{\isachardot}{\kern0pt}cpSnd}\ \isabound{k}{\isacharparenright}{\kern0pt}\ {\isacharparenleft}{\kern0pt}\isaconst{rga{\isachardot}{\kern0pt}cpFst}\ {\isacharparenleft}{\kern0pt}\isaconst{rga{\isachardot}{\kern0pt}cpFst}\ \isabound{k}{\isacharparenright}{\kern0pt}{\isacharparenright}{\kern0pt}\ \isactrlbold {\isasymcdot}\ \isaconst{rga{\isachardot}{\kern0pt}cpSnd}\ {\isacharparenleft}{\kern0pt}\isaconst{rga{\isachardot}{\kern0pt}cpFst}\ \isabound{k}{\isacharparenright}{\kern0pt}\ \isactrlbold {\isasymnoteq}\ \isactrlbold {\isadigit{0}}{\isacharparenright}{\kern0pt}\ {\isasymlongrightarrow}\ \isavar{ent}\ \isabound{{\isasymDelta}}\ {\isacharparenleft}{\kern0pt}\isaconst{rga{\isachardot}{\kern0pt}ndAllT}\ {\isacharparenleft}{\kern0pt}\isaconst{fo{\isacharunderscore}{\kern0pt}struct{\isachardot}{\kern0pt}cz{\isacharunderscore}{\kern0pt}NT}\ \isavar{sAll}\ {\isacharparenleft}{\kern0pt}{\isasymlambda}\isabound{x}\ \isabound{e}{\isachardot}{\kern0pt}\ \isavar{sPair}\ {\isacharparenleft}{\kern0pt}\isavar{sPair}\ \isabound{x}\ \isabound{x}{\isacharparenright}{\kern0pt}\ {\isacharparenleft}{\kern0pt}\isavar{sPair}\ \isabound{x}\ \isabound{e}{\isacharparenright}{\kern0pt}{\isacharparenright}{\kern0pt}\ {\isacharparenleft}{\kern0pt}\isaconst{kur{\isacharunderscore}{\kern0pt}fo{\isachardot}{\kern0pt}zsx{\isacharunderscore}{\kern0pt}At}\ \isavar{sEq}\ \isavar{sMem}\ \isavar{sAll}\ \isavar{sPair}\ \isavar{sUni}\ \isavar{sSep}\ \isavar{sEmp}\ \isavar{sRep}{\isacharparenright}{\kern0pt}{\isacharparenright}{\kern0pt}\ {\isacharparenleft}{\kern0pt}\isaconst{rga{\isachardot}{\kern0pt}cpSnd}\ \isabound{k}{\isacharparenright}{\kern0pt}{\isacharparenright}{\kern0pt}\ {\isasymlongrightarrow}\ \isavar{ent}\ \isabound{{\isasymDelta}}\ {\isacharparenleft}{\kern0pt}\isaconst{rga{\isachardot}{\kern0pt}cmp}\ {\isacharparenleft}{\kern0pt}\isaconst{rga{\isachardot}{\kern0pt}validChkD}\ \isavar{Dt}{\isacharparenright}{\kern0pt}\ \isactrlbold {\isasymcdot}\ {\isacharparenleft}{\kern0pt}\isactrlbold S\ \isabound{k}{\isacharparenright}{\kern0pt}\ \isactrlbold {\isasymcdot}\ {\isacharparenleft}{\kern0pt}\isactrlbold S\ \isabound{k}{\isacharparenright}{\kern0pt}\ \isactrlbold {\isacharequal}{\kern0pt}\ \isactrlbold n\isaconst{Suc}\ {\isadigit{0}}{\isacharparenright}{\kern0pt}\ {\isasymlongrightarrow}\ \isavar{ent}\ \isabound{{\isasymDelta}}\ {\isacharparenleft}{\kern0pt}\isaconst{fo{\isacharunderscore}{\kern0pt}struct{\isachardot}{\kern0pt}cz{\isacharunderscore}{\kern0pt}NT}\ \isavar{sAll}\ {\isacharparenleft}{\kern0pt}{\isasymlambda}\isabound{x}\ \isabound{e}{\isachardot}{\kern0pt}\ \isavar{sPair}\ {\isacharparenleft}{\kern0pt}\isavar{sPair}\ \isabound{x}\ \isabound{x}{\isacharparenright}{\kern0pt}\ {\isacharparenleft}{\kern0pt}\isavar{sPair}\ \isabound{x}\ \isabound{e}{\isacharparenright}{\kern0pt}{\isacharparenright}{\kern0pt}\ {\isacharparenleft}{\kern0pt}\isaconst{kur{\isacharunderscore}{\kern0pt}fo{\isachardot}{\kern0pt}zsx{\isacharunderscore}{\kern0pt}At}\ \isavar{sEq}\ \isavar{sMem}\ \isavar{sAll}\ \isavar{sPair}\ \isavar{sUni}\ \isavar{sSep}\ \isavar{sEmp}\ \isavar{sRep}{\isacharparenright}{\kern0pt}\ \isactrlbold {\isasymcdot}\ \isaconst{rga{\isachardot}{\kern0pt}cpFst}\ \isabound{k}{\isacharparenright}{\kern0pt}}%
}%
\SNIP{Hybrids-Paper-Statements:thm:cz-arm-axRep+1-0}{%
\isakeywordONE{thm}\isamarkupfalse%
\ cz{\isacharunderscore}{\kern0pt}arm{\isacharunderscore}{\kern0pt}axRep%
\isanewline%
}%
\SNIP{Hybrids-Paper-Statements:thm:cz-arm-axRep+1-1}{%
\isa{\isaconst{cz{\isacharunderscore}{\kern0pt}zfa}\ \isavar{sS}\ \isavar{sEq}\ \isavar{sMem}\ \isavar{sAll}\ \isavar{W}\ \isavar{HS}\ \isavar{ent}\ \isavar{sPair}\ \isavar{sUni}\ \isavar{sSep}\ \isavar{sEmp}\ \isavar{sRep}\ \isavar{sPow}\ \isavar{sCh}\ {\isasymLongrightarrow}\ {\isasymforall}\isabound{{\isasymDelta}}\ \isabound{k}{\isachardot}{\kern0pt}\ \isaconst{wfcW}\ \isavar{W}\ \isabound{{\isasymDelta}}\ {\isasymlongrightarrow}\ {\isacharparenleft}{\kern0pt}{\isasymforall}\isabound{{\isasymphi}}{\isachardot}{\kern0pt}\ \isavar{ent}\ \isavar{Gk}\ \isabound{{\isasymphi}}\ {\isasymlongrightarrow}\ \isavar{ent}\ \isabound{{\isasymDelta}}\ \isabound{{\isasymphi}}{\isacharparenright}{\kern0pt}\ {\isasymlongrightarrow}\ \isaconst{wft}\ \isabound{k}\ {\isasymlongrightarrow}\ \isavar{ent}\ \isabound{{\isasymDelta}}\ {\isacharparenleft}{\kern0pt}\isabound{k}\ \isactrlbold N{\isacharparenright}{\kern0pt}\ {\isasymlongrightarrow}\ \isavar{ent}\ \isabound{{\isasymDelta}}\ {\isacharparenleft}{\kern0pt}\isaconst{rga{\isachardot}{\kern0pt}cmp}\ \isaconst{rga{\isachardot}{\kern0pt}cz{\isacharunderscore}{\kern0pt}axRepIdx}\ \isactrlbold {\isasymcdot}\ \isaconst{rga{\isachardot}{\kern0pt}cpPair}\ {\isacharparenleft}{\kern0pt}\isaconst{rga{\isachardot}{\kern0pt}cpSnd}\ \isabound{k}{\isacharparenright}{\kern0pt}\ {\isacharparenleft}{\kern0pt}\isaconst{rga{\isachardot}{\kern0pt}cpFst}\ {\isacharparenleft}{\kern0pt}\isaconst{rga{\isachardot}{\kern0pt}cpFst}\ \isabound{k}{\isacharparenright}{\kern0pt}{\isacharparenright}{\kern0pt}\ \isactrlbold {\isasymcdot}\ \isaconst{rga{\isachardot}{\kern0pt}cpSnd}\ {\isacharparenleft}{\kern0pt}\isaconst{rga{\isachardot}{\kern0pt}cpFst}\ \isabound{k}{\isacharparenright}{\kern0pt}\ \isactrlbold {\isasymnoteq}\ \isactrlbold {\isadigit{0}}{\isacharparenright}{\kern0pt}\ {\isasymlongrightarrow}\ \isavar{ent}\ \isabound{{\isasymDelta}}\ {\isacharparenleft}{\kern0pt}\isaconst{rga{\isachardot}{\kern0pt}ndAllT}\ {\isacharparenleft}{\kern0pt}\isaconst{fo{\isacharunderscore}{\kern0pt}struct{\isachardot}{\kern0pt}cz{\isacharunderscore}{\kern0pt}NT}\ \isavar{sAll}\ {\isacharparenleft}{\kern0pt}{\isasymlambda}\isabound{x}\ \isabound{e}{\isachardot}{\kern0pt}\ \isavar{sPair}\ {\isacharparenleft}{\kern0pt}\isavar{sPair}\ \isabound{x}\ \isabound{x}{\isacharparenright}{\kern0pt}\ {\isacharparenleft}{\kern0pt}\isavar{sPair}\ \isabound{x}\ \isabound{e}{\isacharparenright}{\kern0pt}{\isacharparenright}{\kern0pt}\ {\isacharparenleft}{\kern0pt}\isaconst{kur{\isacharunderscore}{\kern0pt}fo{\isachardot}{\kern0pt}zsx{\isacharunderscore}{\kern0pt}At}\ \isavar{sEq}\ \isavar{sMem}\ \isavar{sAll}\ \isavar{sPair}\ \isavar{sUni}\ \isavar{sSep}\ \isavar{sEmp}\ \isavar{sRep}{\isacharparenright}{\kern0pt}{\isacharparenright}{\kern0pt}\ {\isacharparenleft}{\kern0pt}\isaconst{rga{\isachardot}{\kern0pt}cpSnd}\ \isabound{k}{\isacharparenright}{\kern0pt}{\isacharparenright}{\kern0pt}\ {\isasymlongrightarrow}\ \isavar{ent}\ \isabound{{\isasymDelta}}\ {\isacharparenleft}{\kern0pt}\isaconst{rga{\isachardot}{\kern0pt}cmp}\ {\isacharparenleft}{\kern0pt}\isaconst{rga{\isachardot}{\kern0pt}validChkD}\ \isavar{Dt}{\isacharparenright}{\kern0pt}\ \isactrlbold {\isasymcdot}\ {\isacharparenleft}{\kern0pt}\isactrlbold S\ \isabound{k}{\isacharparenright}{\kern0pt}\ \isactrlbold {\isasymcdot}\ {\isacharparenleft}{\kern0pt}\isactrlbold S\ \isabound{k}{\isacharparenright}{\kern0pt}\ \isactrlbold {\isacharequal}{\kern0pt}\ \isactrlbold n\isaconst{Suc}\ {\isadigit{0}}{\isacharparenright}{\kern0pt}\ {\isasymlongrightarrow}\ \isavar{ent}\ \isabound{{\isasymDelta}}\ {\isacharparenleft}{\kern0pt}\isaconst{fo{\isacharunderscore}{\kern0pt}struct{\isachardot}{\kern0pt}cz{\isacharunderscore}{\kern0pt}NT}\ \isavar{sAll}\ {\isacharparenleft}{\kern0pt}{\isasymlambda}\isabound{x}\ \isabound{e}{\isachardot}{\kern0pt}\ \isavar{sPair}\ {\isacharparenleft}{\kern0pt}\isavar{sPair}\ \isabound{x}\ \isabound{x}{\isacharparenright}{\kern0pt}\ {\isacharparenleft}{\kern0pt}\isavar{sPair}\ \isabound{x}\ \isabound{e}{\isacharparenright}{\kern0pt}{\isacharparenright}{\kern0pt}\ {\isacharparenleft}{\kern0pt}\isaconst{kur{\isacharunderscore}{\kern0pt}fo{\isachardot}{\kern0pt}zsx{\isacharunderscore}{\kern0pt}At}\ \isavar{sEq}\ \isavar{sMem}\ \isavar{sAll}\ \isavar{sPair}\ \isavar{sUni}\ \isavar{sSep}\ \isavar{sEmp}\ \isavar{sRep}{\isacharparenright}{\kern0pt}\ \isactrlbold {\isasymcdot}\ \isaconst{rga{\isachardot}{\kern0pt}cpFst}\ \isabound{k}{\isacharparenright}{\kern0pt}}%
}%
\SNIP{Hybrids-Paper-Statements:thm:cz-arm-axRepS+1-0}{%
\isakeywordONE{thm}\isamarkupfalse%
\ cz{\isacharunderscore}{\kern0pt}arm{\isacharunderscore}{\kern0pt}axRepS%
\isanewline%
}%
\SNIP{Hybrids-Paper-Statements:thm:cz-arm-axRepS+1-1}{%
\isa{\isaconst{cz{\isacharunderscore}{\kern0pt}zfa}\ \isavar{sS}\ \isavar{sEq}\ \isavar{sMem}\ \isavar{sAll}\ \isavar{W}\ \isavar{HS}\ \isavar{ent}\ \isavar{sPair}\ \isavar{sUni}\ \isavar{sSep}\ \isavar{sEmp}\ \isavar{sRep}\ \isavar{sPow}\ \isavar{sCh}\ {\isasymLongrightarrow}\ {\isasymforall}\isabound{{\isasymDelta}}\ \isabound{k}{\isachardot}{\kern0pt}\ \isaconst{wfcW}\ \isavar{W}\ \isabound{{\isasymDelta}}\ {\isasymlongrightarrow}\ {\isacharparenleft}{\kern0pt}{\isasymforall}\isabound{{\isasymphi}}{\isachardot}{\kern0pt}\ \isavar{ent}\ \isavar{Gk}\ \isabound{{\isasymphi}}\ {\isasymlongrightarrow}\ \isavar{ent}\ \isabound{{\isasymDelta}}\ \isabound{{\isasymphi}}{\isacharparenright}{\kern0pt}\ {\isasymlongrightarrow}\ \isaconst{wft}\ \isabound{k}\ {\isasymlongrightarrow}\ \isavar{ent}\ \isabound{{\isasymDelta}}\ {\isacharparenleft}{\kern0pt}\isabound{k}\ \isactrlbold N{\isacharparenright}{\kern0pt}\ {\isasymlongrightarrow}\ \isavar{ent}\ \isabound{{\isasymDelta}}\ {\isacharparenleft}{\kern0pt}\isaconst{rga{\isachardot}{\kern0pt}cmp}\ \isaconst{rga{\isachardot}{\kern0pt}cz{\isacharunderscore}{\kern0pt}axRepSIdx}\ \isactrlbold {\isasymcdot}\ \isaconst{rga{\isachardot}{\kern0pt}cpPair}\ {\isacharparenleft}{\kern0pt}\isaconst{rga{\isachardot}{\kern0pt}cpSnd}\ \isabound{k}{\isacharparenright}{\kern0pt}\ {\isacharparenleft}{\kern0pt}\isaconst{rga{\isachardot}{\kern0pt}cpFst}\ {\isacharparenleft}{\kern0pt}\isaconst{rga{\isachardot}{\kern0pt}cpFst}\ \isabound{k}{\isacharparenright}{\kern0pt}{\isacharparenright}{\kern0pt}\ \isactrlbold {\isasymcdot}\ \isaconst{rga{\isachardot}{\kern0pt}cpSnd}\ {\isacharparenleft}{\kern0pt}\isaconst{rga{\isachardot}{\kern0pt}cpFst}\ \isabound{k}{\isacharparenright}{\kern0pt}\ \isactrlbold {\isasymnoteq}\ \isactrlbold {\isadigit{0}}{\isacharparenright}{\kern0pt}\ {\isasymlongrightarrow}\ \isavar{ent}\ \isabound{{\isasymDelta}}\ {\isacharparenleft}{\kern0pt}\isaconst{rga{\isachardot}{\kern0pt}ndAllT}\ {\isacharparenleft}{\kern0pt}\isaconst{fo{\isacharunderscore}{\kern0pt}struct{\isachardot}{\kern0pt}cz{\isacharunderscore}{\kern0pt}NT}\ \isavar{sAll}\ {\isacharparenleft}{\kern0pt}{\isasymlambda}\isabound{x}\ \isabound{e}{\isachardot}{\kern0pt}\ \isavar{sPair}\ {\isacharparenleft}{\kern0pt}\isavar{sPair}\ \isabound{x}\ \isabound{x}{\isacharparenright}{\kern0pt}\ {\isacharparenleft}{\kern0pt}\isavar{sPair}\ \isabound{x}\ \isabound{e}{\isacharparenright}{\kern0pt}{\isacharparenright}{\kern0pt}\ {\isacharparenleft}{\kern0pt}\isaconst{kur{\isacharunderscore}{\kern0pt}fo{\isachardot}{\kern0pt}zsx{\isacharunderscore}{\kern0pt}At}\ \isavar{sEq}\ \isavar{sMem}\ \isavar{sAll}\ \isavar{sPair}\ \isavar{sUni}\ \isavar{sSep}\ \isavar{sEmp}\ \isavar{sRep}{\isacharparenright}{\kern0pt}{\isacharparenright}{\kern0pt}\ {\isacharparenleft}{\kern0pt}\isaconst{rga{\isachardot}{\kern0pt}cpSnd}\ \isabound{k}{\isacharparenright}{\kern0pt}{\isacharparenright}{\kern0pt}\ {\isasymlongrightarrow}\ \isavar{ent}\ \isabound{{\isasymDelta}}\ {\isacharparenleft}{\kern0pt}\isaconst{rga{\isachardot}{\kern0pt}cmp}\ {\isacharparenleft}{\kern0pt}\isaconst{rga{\isachardot}{\kern0pt}validChkD}\ \isavar{Dt}{\isacharparenright}{\kern0pt}\ \isactrlbold {\isasymcdot}\ {\isacharparenleft}{\kern0pt}\isactrlbold S\ \isabound{k}{\isacharparenright}{\kern0pt}\ \isactrlbold {\isasymcdot}\ {\isacharparenleft}{\kern0pt}\isactrlbold S\ \isabound{k}{\isacharparenright}{\kern0pt}\ \isactrlbold {\isacharequal}{\kern0pt}\ \isactrlbold n\isaconst{Suc}\ {\isadigit{0}}{\isacharparenright}{\kern0pt}\ {\isasymlongrightarrow}\ \isavar{ent}\ \isabound{{\isasymDelta}}\ {\isacharparenleft}{\kern0pt}\isaconst{fo{\isacharunderscore}{\kern0pt}struct{\isachardot}{\kern0pt}cz{\isacharunderscore}{\kern0pt}NT}\ \isavar{sAll}\ {\isacharparenleft}{\kern0pt}{\isasymlambda}\isabound{x}\ \isabound{e}{\isachardot}{\kern0pt}\ \isavar{sPair}\ {\isacharparenleft}{\kern0pt}\isavar{sPair}\ \isabound{x}\ \isabound{x}{\isacharparenright}{\kern0pt}\ {\isacharparenleft}{\kern0pt}\isavar{sPair}\ \isabound{x}\ \isabound{e}{\isacharparenright}{\kern0pt}{\isacharparenright}{\kern0pt}\ {\isacharparenleft}{\kern0pt}\isaconst{kur{\isacharunderscore}{\kern0pt}fo{\isachardot}{\kern0pt}zsx{\isacharunderscore}{\kern0pt}At}\ \isavar{sEq}\ \isavar{sMem}\ \isavar{sAll}\ \isavar{sPair}\ \isavar{sUni}\ \isavar{sSep}\ \isavar{sEmp}\ \isavar{sRep}{\isacharparenright}{\kern0pt}\ \isactrlbold {\isasymcdot}\ \isaconst{rga{\isachardot}{\kern0pt}cpFst}\ \isabound{k}{\isacharparenright}{\kern0pt}}%
}%
\SNIP{Hybrids-Paper-Statements:thm:cz-arm-axSepS+1-0}{%
\isakeywordONE{thm}\isamarkupfalse%
\ cz{\isacharunderscore}{\kern0pt}arm{\isacharunderscore}{\kern0pt}axSepS%
\isanewline%
}%
\SNIP{Hybrids-Paper-Statements:thm:cz-arm-axSepS+1-1}{%
\isa{\isaconst{cz{\isacharunderscore}{\kern0pt}zfa}\ \isavar{sS}\ \isavar{sEq}\ \isavar{sMem}\ \isavar{sAll}\ \isavar{W}\ \isavar{HS}\ \isavar{ent}\ \isavar{sPair}\ \isavar{sUni}\ \isavar{sSep}\ \isavar{sEmp}\ \isavar{sRep}\ \isavar{sPow}\ \isavar{sCh}\ {\isasymLongrightarrow}\ {\isasymforall}\isabound{{\isasymDelta}}\ \isabound{k}{\isachardot}{\kern0pt}\ \isaconst{wfcW}\ \isavar{W}\ \isabound{{\isasymDelta}}\ {\isasymlongrightarrow}\ {\isacharparenleft}{\kern0pt}{\isasymforall}\isabound{{\isasymphi}}{\isachardot}{\kern0pt}\ \isavar{ent}\ \isavar{Gk}\ \isabound{{\isasymphi}}\ {\isasymlongrightarrow}\ \isavar{ent}\ \isabound{{\isasymDelta}}\ \isabound{{\isasymphi}}{\isacharparenright}{\kern0pt}\ {\isasymlongrightarrow}\ \isaconst{wft}\ \isabound{k}\ {\isasymlongrightarrow}\ \isavar{ent}\ \isabound{{\isasymDelta}}\ {\isacharparenleft}{\kern0pt}\isabound{k}\ \isactrlbold N{\isacharparenright}{\kern0pt}\ {\isasymlongrightarrow}\ \isavar{ent}\ \isabound{{\isasymDelta}}\ {\isacharparenleft}{\kern0pt}\isaconst{rga{\isachardot}{\kern0pt}cmp}\ \isaconst{rga{\isachardot}{\kern0pt}cz{\isacharunderscore}{\kern0pt}axSepSIdx}\ \isactrlbold {\isasymcdot}\ \isaconst{rga{\isachardot}{\kern0pt}cpPair}\ {\isacharparenleft}{\kern0pt}\isaconst{rga{\isachardot}{\kern0pt}cpSnd}\ \isabound{k}{\isacharparenright}{\kern0pt}\ {\isacharparenleft}{\kern0pt}\isaconst{rga{\isachardot}{\kern0pt}cpFst}\ {\isacharparenleft}{\kern0pt}\isaconst{rga{\isachardot}{\kern0pt}cpFst}\ \isabound{k}{\isacharparenright}{\kern0pt}{\isacharparenright}{\kern0pt}\ \isactrlbold {\isasymcdot}\ \isaconst{rga{\isachardot}{\kern0pt}cpSnd}\ {\isacharparenleft}{\kern0pt}\isaconst{rga{\isachardot}{\kern0pt}cpFst}\ \isabound{k}{\isacharparenright}{\kern0pt}\ \isactrlbold {\isasymnoteq}\ \isactrlbold {\isadigit{0}}{\isacharparenright}{\kern0pt}\ {\isasymlongrightarrow}\ \isavar{ent}\ \isabound{{\isasymDelta}}\ {\isacharparenleft}{\kern0pt}\isaconst{rga{\isachardot}{\kern0pt}ndAllT}\ {\isacharparenleft}{\kern0pt}\isaconst{fo{\isacharunderscore}{\kern0pt}struct{\isachardot}{\kern0pt}cz{\isacharunderscore}{\kern0pt}NT}\ \isavar{sAll}\ {\isacharparenleft}{\kern0pt}{\isasymlambda}\isabound{x}\ \isabound{e}{\isachardot}{\kern0pt}\ \isavar{sPair}\ {\isacharparenleft}{\kern0pt}\isavar{sPair}\ \isabound{x}\ \isabound{x}{\isacharparenright}{\kern0pt}\ {\isacharparenleft}{\kern0pt}\isavar{sPair}\ \isabound{x}\ \isabound{e}{\isacharparenright}{\kern0pt}{\isacharparenright}{\kern0pt}\ {\isacharparenleft}{\kern0pt}\isaconst{kur{\isacharunderscore}{\kern0pt}fo{\isachardot}{\kern0pt}zsx{\isacharunderscore}{\kern0pt}At}\ \isavar{sEq}\ \isavar{sMem}\ \isavar{sAll}\ \isavar{sPair}\ \isavar{sUni}\ \isavar{sSep}\ \isavar{sEmp}\ \isavar{sRep}{\isacharparenright}{\kern0pt}{\isacharparenright}{\kern0pt}\ {\isacharparenleft}{\kern0pt}\isaconst{rga{\isachardot}{\kern0pt}cpSnd}\ \isabound{k}{\isacharparenright}{\kern0pt}{\isacharparenright}{\kern0pt}\ {\isasymlongrightarrow}\ \isavar{ent}\ \isabound{{\isasymDelta}}\ {\isacharparenleft}{\kern0pt}\isaconst{rga{\isachardot}{\kern0pt}cmp}\ {\isacharparenleft}{\kern0pt}\isaconst{rga{\isachardot}{\kern0pt}validChkD}\ \isavar{Dt}{\isacharparenright}{\kern0pt}\ \isactrlbold {\isasymcdot}\ {\isacharparenleft}{\kern0pt}\isactrlbold S\ \isabound{k}{\isacharparenright}{\kern0pt}\ \isactrlbold {\isasymcdot}\ {\isacharparenleft}{\kern0pt}\isactrlbold S\ \isabound{k}{\isacharparenright}{\kern0pt}\ \isactrlbold {\isacharequal}{\kern0pt}\ \isactrlbold n\isaconst{Suc}\ {\isadigit{0}}{\isacharparenright}{\kern0pt}\ {\isasymlongrightarrow}\ \isavar{ent}\ \isabound{{\isasymDelta}}\ {\isacharparenleft}{\kern0pt}\isaconst{fo{\isacharunderscore}{\kern0pt}struct{\isachardot}{\kern0pt}cz{\isacharunderscore}{\kern0pt}NT}\ \isavar{sAll}\ {\isacharparenleft}{\kern0pt}{\isasymlambda}\isabound{x}\ \isabound{e}{\isachardot}{\kern0pt}\ \isavar{sPair}\ {\isacharparenleft}{\kern0pt}\isavar{sPair}\ \isabound{x}\ \isabound{x}{\isacharparenright}{\kern0pt}\ {\isacharparenleft}{\kern0pt}\isavar{sPair}\ \isabound{x}\ \isabound{e}{\isacharparenright}{\kern0pt}{\isacharparenright}{\kern0pt}\ {\isacharparenleft}{\kern0pt}\isaconst{kur{\isacharunderscore}{\kern0pt}fo{\isachardot}{\kern0pt}zsx{\isacharunderscore}{\kern0pt}At}\ \isavar{sEq}\ \isavar{sMem}\ \isavar{sAll}\ \isavar{sPair}\ \isavar{sUni}\ \isavar{sSep}\ \isavar{sEmp}\ \isavar{sRep}{\isacharparenright}{\kern0pt}\ \isactrlbold {\isasymcdot}\ \isaconst{rga{\isachardot}{\kern0pt}cpFst}\ \isabound{k}{\isacharparenright}{\kern0pt}}%
}%
\SNIP{Hybrids-Paper-Statements:thm:cz-arm-axUnion+1-0}{%
\isakeywordONE{thm}\isamarkupfalse%
\ cz{\isacharunderscore}{\kern0pt}arm{\isacharunderscore}{\kern0pt}axUnion%
\isanewline%
}%
\SNIP{Hybrids-Paper-Statements:thm:cz-arm-axUnion+1-1}{%
\isa{\isaconst{cz{\isacharunderscore}{\kern0pt}zfa}\ \isavar{sS}\ \isavar{sEq}\ \isavar{sMem}\ \isavar{sAll}\ \isavar{W}\ \isavar{HS}\ \isavar{ent}\ \isavar{sPair}\ \isavar{sUni}\ \isavar{sSep}\ \isavar{sEmp}\ \isavar{sRep}\ \isavar{sPow}\ \isavar{sCh}\ {\isasymLongrightarrow}\ {\isasymforall}\isabound{{\isasymDelta}}\ \isabound{k}{\isachardot}{\kern0pt}\ \isaconst{wfcW}\ \isavar{W}\ \isabound{{\isasymDelta}}\ {\isasymlongrightarrow}\ {\isacharparenleft}{\kern0pt}{\isasymforall}\isabound{{\isasymphi}}{\isachardot}{\kern0pt}\ \isavar{ent}\ \isavar{Gk}\ \isabound{{\isasymphi}}\ {\isasymlongrightarrow}\ \isavar{ent}\ \isabound{{\isasymDelta}}\ \isabound{{\isasymphi}}{\isacharparenright}{\kern0pt}\ {\isasymlongrightarrow}\ \isaconst{wft}\ \isabound{k}\ {\isasymlongrightarrow}\ \isavar{ent}\ \isabound{{\isasymDelta}}\ {\isacharparenleft}{\kern0pt}\isabound{k}\ \isactrlbold N{\isacharparenright}{\kern0pt}\ {\isasymlongrightarrow}\ \isavar{ent}\ \isabound{{\isasymDelta}}\ {\isacharparenleft}{\kern0pt}\isaconst{rga{\isachardot}{\kern0pt}cmp}\ {\isacharparenleft}{\kern0pt}\isaconst{rga{\isachardot}{\kern0pt}cz{\isacharunderscore}{\kern0pt}axIdx}\ {\isacharparenleft}{\kern0pt}\isaconst{zf{\isacharunderscore}{\kern0pt}syntax{\isachardot}{\kern0pt}zf{\isacharunderscore}{\kern0pt}union}\ {\isasymlbrace}\isaconst{roNot}{\isasymrbrace}\ {\isasymlbrace}\isaconst{roOr}{\isasymrbrace}\ {\isadigit{1}}{\isadigit{0}}\ {\isadigit{1}}{\isadigit{1}}{\isacharparenright}{\kern0pt}{\isacharparenright}{\kern0pt}\ \isactrlbold {\isasymcdot}\ \isaconst{rga{\isachardot}{\kern0pt}cpPair}\ {\isacharparenleft}{\kern0pt}\isaconst{rga{\isachardot}{\kern0pt}cpSnd}\ \isabound{k}{\isacharparenright}{\kern0pt}\ {\isacharparenleft}{\kern0pt}\isaconst{rga{\isachardot}{\kern0pt}cpFst}\ {\isacharparenleft}{\kern0pt}\isaconst{rga{\isachardot}{\kern0pt}cpFst}\ \isabound{k}{\isacharparenright}{\kern0pt}{\isacharparenright}{\kern0pt}\ \isactrlbold {\isasymcdot}\ \isaconst{rga{\isachardot}{\kern0pt}cpSnd}\ {\isacharparenleft}{\kern0pt}\isaconst{rga{\isachardot}{\kern0pt}cpFst}\ \isabound{k}{\isacharparenright}{\kern0pt}\ \isactrlbold {\isasymnoteq}\ \isactrlbold {\isadigit{0}}{\isacharparenright}{\kern0pt}\ {\isasymlongrightarrow}\ \isavar{ent}\ \isabound{{\isasymDelta}}\ {\isacharparenleft}{\kern0pt}\isaconst{rga{\isachardot}{\kern0pt}ndAllT}\ {\isacharparenleft}{\kern0pt}\isaconst{fo{\isacharunderscore}{\kern0pt}struct{\isachardot}{\kern0pt}cz{\isacharunderscore}{\kern0pt}NT}\ \isavar{sAll}\ {\isacharparenleft}{\kern0pt}{\isasymlambda}\isabound{x}\ \isabound{e}{\isachardot}{\kern0pt}\ \isavar{sPair}\ {\isacharparenleft}{\kern0pt}\isavar{sPair}\ \isabound{x}\ \isabound{x}{\isacharparenright}{\kern0pt}\ {\isacharparenleft}{\kern0pt}\isavar{sPair}\ \isabound{x}\ \isabound{e}{\isacharparenright}{\kern0pt}{\isacharparenright}{\kern0pt}\ {\isacharparenleft}{\kern0pt}\isaconst{kur{\isacharunderscore}{\kern0pt}fo{\isachardot}{\kern0pt}zsx{\isacharunderscore}{\kern0pt}At}\ \isavar{sEq}\ \isavar{sMem}\ \isavar{sAll}\ \isavar{sPair}\ \isavar{sUni}\ \isavar{sSep}\ \isavar{sEmp}\ \isavar{sRep}{\isacharparenright}{\kern0pt}{\isacharparenright}{\kern0pt}\ {\isacharparenleft}{\kern0pt}\isaconst{rga{\isachardot}{\kern0pt}cpSnd}\ \isabound{k}{\isacharparenright}{\kern0pt}{\isacharparenright}{\kern0pt}\ {\isasymlongrightarrow}\ \isavar{ent}\ \isabound{{\isasymDelta}}\ {\isacharparenleft}{\kern0pt}\isaconst{rga{\isachardot}{\kern0pt}cmp}\ {\isacharparenleft}{\kern0pt}\isaconst{rga{\isachardot}{\kern0pt}validChkD}\ \isavar{Dt}{\isacharparenright}{\kern0pt}\ \isactrlbold {\isasymcdot}\ {\isacharparenleft}{\kern0pt}\isactrlbold S\ \isabound{k}{\isacharparenright}{\kern0pt}\ \isactrlbold {\isasymcdot}\ {\isacharparenleft}{\kern0pt}\isactrlbold S\ \isabound{k}{\isacharparenright}{\kern0pt}\ \isactrlbold {\isacharequal}{\kern0pt}\ \isactrlbold n\isaconst{Suc}\ {\isadigit{0}}{\isacharparenright}{\kern0pt}\ {\isasymlongrightarrow}\ \isavar{ent}\ \isabound{{\isasymDelta}}\ {\isacharparenleft}{\kern0pt}\isaconst{fo{\isacharunderscore}{\kern0pt}struct{\isachardot}{\kern0pt}cz{\isacharunderscore}{\kern0pt}NT}\ \isavar{sAll}\ {\isacharparenleft}{\kern0pt}{\isasymlambda}\isabound{x}\ \isabound{e}{\isachardot}{\kern0pt}\ \isavar{sPair}\ {\isacharparenleft}{\kern0pt}\isavar{sPair}\ \isabound{x}\ \isabound{x}{\isacharparenright}{\kern0pt}\ {\isacharparenleft}{\kern0pt}\isavar{sPair}\ \isabound{x}\ \isabound{e}{\isacharparenright}{\kern0pt}{\isacharparenright}{\kern0pt}\ {\isacharparenleft}{\kern0pt}\isaconst{kur{\isacharunderscore}{\kern0pt}fo{\isachardot}{\kern0pt}zsx{\isacharunderscore}{\kern0pt}At}\ \isavar{sEq}\ \isavar{sMem}\ \isavar{sAll}\ \isavar{sPair}\ \isavar{sUni}\ \isavar{sSep}\ \isavar{sEmp}\ \isavar{sRep}{\isacharparenright}{\kern0pt}\ \isactrlbold {\isasymcdot}\ \isaconst{rga{\isachardot}{\kern0pt}cpFst}\ \isabound{k}{\isacharparenright}{\kern0pt}}%
}%
\SNIP{Hybrids-Paper-Statements:thm:cz-rep-Sat+1-0}{%
\isakeywordONE{thm}\isamarkupfalse%
\ cz{\isacharunderscore}{\kern0pt}rep{\isacharunderscore}{\kern0pt}Sat%
\isanewline%
}%
\SNIP{Hybrids-Paper-Statements:thm:cz-rep-Sat+1-1}{%
\isa{{\isasymlbrakk}\isaconst{cz{\isacharunderscore}{\kern0pt}zfa}\ \isavar{sS}\ \isavar{sEq}\ \isavar{sMem}\ \isavar{sAll}\ \isavar{W}\ \isavar{HS}\ \isavar{ent}\ \isavar{sPair}\ \isavar{sUni}\ \isavar{sSep}\ \isavar{sEmp}\ \isavar{sRep}\ \isavar{sPow}\ \isavar{sCh}{\isacharsemicolon}{\kern0pt}\ \isaconst{wfcW}\ \isavar{W}\ \isavar{{\isasymGamma}}{\isacharsemicolon}{\kern0pt}\ \isavar{ent}\ \isavar{{\isasymGamma}}\ {\isacharparenleft}{\kern0pt}\isavar{h}\ \isactrlbold N{\isacharparenright}{\kern0pt}{\isacharsemicolon}{\kern0pt}\ \isaconst{wft}\ \isavar{h}{\isacharsemicolon}{\kern0pt}\ \isavar{ent}\ \isavar{{\isasymGamma}}\ {\isacharparenleft}{\kern0pt}\isavar{sS}\ \isavar{e}{\isacharparenright}{\kern0pt}{\isacharsemicolon}{\kern0pt}\ {\isasymAnd}\isabound{j}{\isachardot}{\kern0pt}\ \isavar{ent}\ \isavar{{\isasymGamma}}\ {\isacharparenleft}{\kern0pt}\isavar{H}\ \isabound{j}\ \isactrlbold N{\isacharparenright}{\kern0pt}{\isacharsemicolon}{\kern0pt}\ {\isasymAnd}\isabound{j}{\isachardot}{\kern0pt}\ \isaconst{wft}\ {\isacharparenleft}{\kern0pt}\isavar{H}\ \isabound{j}{\isacharparenright}{\kern0pt}{\isacharsemicolon}{\kern0pt}\ {\isasymAnd}\isabound{j}{\isachardot}{\kern0pt}\ \isavar{ent}\ \isavar{{\isasymGamma}}\ {\isacharparenleft}{\kern0pt}\isavar{X}\ \isabound{j}\ \isactrlbold N{\isacharparenright}{\kern0pt}{\isacharsemicolon}{\kern0pt}\ {\isasymAnd}\isabound{j}{\isachardot}{\kern0pt}\ \isaconst{wft}\ {\isacharparenleft}{\kern0pt}\isavar{X}\ \isabound{j}{\isacharparenright}{\kern0pt}{\isacharsemicolon}{\kern0pt}\ {\isasymAnd}\isabound{j}{\isachardot}{\kern0pt}\ \isavar{ent}\ \isavar{{\isasymGamma}}\ {\isacharparenleft}{\kern0pt}\isavar{X}\ \isabound{j}\ \isactrlbold {\isacharequal}{\kern0pt}\ \isaconst{rga{\isachardot}{\kern0pt}zrn{\isacharunderscore}{\kern0pt}iRen}\ {\isacharparenleft}{\kern0pt}\isaconst{rga{\isachardot}{\kern0pt}zrn{\isacharunderscore}{\kern0pt}mk}\ {\isacharparenleft}{\kern0pt}\isactrlbold n{\isadigit{1}}{\isacharparenright}{\kern0pt}\ {\isacharparenleft}{\kern0pt}\isactrlbold S\ \isactrlbold {\isadigit{0}}{\isacharparenright}{\kern0pt}\ {\isacharparenleft}{\kern0pt}\isactrlbold n\isaconst{Suc}\ {\isacharparenleft}{\kern0pt}\isaconst{cz{\isacharunderscore}{\kern0pt}rb}\ \isabound{j}{\isacharparenright}{\kern0pt}{\isacharparenright}{\kern0pt}\ {\isacharparenleft}{\kern0pt}\isactrlbold n{\isadigit{5}}{\isacharparenright}{\kern0pt}{\isacharparenright}{\kern0pt}\ \isavar{h}{\isacharparenright}{\kern0pt}{\isacharsemicolon}{\kern0pt}\ {\isasymAnd}\isabound{j}{\isachardot}{\kern0pt}\ \isavar{ent}\ \isavar{{\isasymGamma}}\ {\isacharparenleft}{\kern0pt}\isavar{H}\ \isabound{j}\ \isactrlbold {\isacharequal}{\kern0pt}\ \isaconst{rga{\isachardot}{\kern0pt}zrn{\isacharunderscore}{\kern0pt}iRen}\ {\isacharparenleft}{\kern0pt}\isaconst{rga{\isachardot}{\kern0pt}zrn{\isacharunderscore}{\kern0pt}mk}\ {\isacharparenleft}{\kern0pt}\isactrlbold n{\isadigit{0}}{\isacharparenright}{\kern0pt}\ {\isacharparenleft}{\kern0pt}\isactrlbold S\ \isactrlbold {\isadigit{0}}{\isacharparenright}{\kern0pt}\ {\isacharparenleft}{\kern0pt}\isactrlbold n\isaconst{cz{\isacharunderscore}{\kern0pt}ra}\ \isabound{j}{\isacharparenright}{\kern0pt}\ {\isacharparenleft}{\kern0pt}\isactrlbold n{\isadigit{0}}{\isacharparenright}{\kern0pt}{\isacharparenright}{\kern0pt}\ {\isacharparenleft}{\kern0pt}\isavar{X}\ \isabound{j}{\isacharparenright}{\kern0pt}{\isacharparenright}{\kern0pt}{\isasymrbrakk}\ {\isasymLongrightarrow}\ \isavar{ent}\ \isavar{{\isasymGamma}}\ {\isacharparenleft}{\kern0pt}\isaconst{fo{\isacharunderscore}{\kern0pt}struct{\isachardot}{\kern0pt}zsx{\isacharunderscore}{\kern0pt}Sat}\ \isavar{sAll}\ {\isacharparenleft}{\kern0pt}{\isasymlambda}\isabound{x}\ \isabound{e}{\isachardot}{\kern0pt}\ \isavar{sPair}\ {\isacharparenleft}{\kern0pt}\isavar{sPair}\ \isabound{x}\ \isabound{x}{\isacharparenright}{\kern0pt}\ {\isacharparenleft}{\kern0pt}\isavar{sPair}\ \isabound{x}\ \isabound{e}{\isacharparenright}{\kern0pt}{\isacharparenright}{\kern0pt}\ {\isacharparenleft}{\kern0pt}\isaconst{kur{\isacharunderscore}{\kern0pt}fo{\isachardot}{\kern0pt}zsx{\isacharunderscore}{\kern0pt}At}\ \isavar{sEq}\ \isavar{sMem}\ \isavar{sAll}\ \isavar{sPair}\ \isavar{sUni}\ \isavar{sSep}\ \isavar{sEmp}\ \isavar{sRep}{\isacharparenright}{\kern0pt}\ {\isacharparenleft}{\kern0pt}\isaconst{rga{\isachardot}{\kern0pt}cz{\isacharunderscore}{\kern0pt}tcode}\ \isaconst{cz{\isacharunderscore}{\kern0pt}repT}\ \isavar{H}{\isacharparenright}{\kern0pt}\ \isavar{e}{\isacharparenright}{\kern0pt}}%
}%
\SNIP{Hybrids-Paper-Statements:thm:cz-strict-arms+1-0}{%
\isakeywordONE{thm}\isamarkupfalse%
\ cz{\isacharunderscore}{\kern0pt}strict{\isacharunderscore}{\kern0pt}arms%
\isanewline%
}%
\SNIP{Hybrids-Paper-Statements:thm:cz-strict-arms+1-1}{%
\isa{{\isasymlbrakk}\isaconst{cz{\isacharunderscore}{\kern0pt}zfa}\ \isavar{sS}\ \isavar{sEq}\ \isavar{sMem}\ \isavar{sAll}\ \isavar{W}\ \isavar{HS}\ \isavar{ent}\ \isavar{sPair}\ \isavar{sUni}\ \isavar{sSep}\ \isavar{sEmp}\ \isavar{sRep}\ \isavar{sPow}\ \isavar{sCh}{\isacharsemicolon}{\kern0pt}\ {\isasymAnd}\isabound{E}\ \isabound{Dt}{\isachardot}{\kern0pt}\ \isabound{E}\ {\isasymin}\ \isaconst{set}\ \isavar{Xs}\ {\isasymLongrightarrow}\ {\isasymforall}\isabound{{\isasymDelta}}\ \isabound{k}{\isachardot}{\kern0pt}\ \isaconst{wfcW}\ \isavar{W}\ \isabound{{\isasymDelta}}\ {\isasymlongrightarrow}\ {\isacharparenleft}{\kern0pt}{\isasymforall}\isabound{{\isasymphi}}{\isachardot}{\kern0pt}\ \isavar{ent}\ \isavar{Gk}\ \isabound{{\isasymphi}}\ {\isasymlongrightarrow}\ \isavar{ent}\ \isabound{{\isasymDelta}}\ \isabound{{\isasymphi}}{\isacharparenright}{\kern0pt}\ {\isasymlongrightarrow}\ \isaconst{wft}\ \isabound{k}\ {\isasymlongrightarrow}\ \isavar{ent}\ \isabound{{\isasymDelta}}\ {\isacharparenleft}{\kern0pt}\isabound{k}\ \isactrlbold N{\isacharparenright}{\kern0pt}\ {\isasymlongrightarrow}\ \isavar{ent}\ \isabound{{\isasymDelta}}\ {\isacharparenleft}{\kern0pt}\isaconst{rga{\isachardot}{\kern0pt}cmp}\ \isabound{E}\ \isactrlbold {\isasymcdot}\ \isaconst{rga{\isachardot}{\kern0pt}cpPair}\ {\isacharparenleft}{\kern0pt}\isaconst{rga{\isachardot}{\kern0pt}cpSnd}\ \isabound{k}{\isacharparenright}{\kern0pt}\ {\isacharparenleft}{\kern0pt}\isaconst{rga{\isachardot}{\kern0pt}cpFst}\ {\isacharparenleft}{\kern0pt}\isaconst{rga{\isachardot}{\kern0pt}cpFst}\ \isabound{k}{\isacharparenright}{\kern0pt}{\isacharparenright}{\kern0pt}\ \isactrlbold {\isasymcdot}\ \isaconst{rga{\isachardot}{\kern0pt}cpSnd}\ {\isacharparenleft}{\kern0pt}\isaconst{rga{\isachardot}{\kern0pt}cpFst}\ \isabound{k}{\isacharparenright}{\kern0pt}\ \isactrlbold {\isasymnoteq}\ \isactrlbold {\isadigit{0}}{\isacharparenright}{\kern0pt}\ {\isasymlongrightarrow}\ \isavar{ent}\ \isabound{{\isasymDelta}}\ {\isacharparenleft}{\kern0pt}\isaconst{rga{\isachardot}{\kern0pt}ndAllT}\ {\isacharparenleft}{\kern0pt}\isaconst{fo{\isacharunderscore}{\kern0pt}struct{\isachardot}{\kern0pt}cz{\isacharunderscore}{\kern0pt}NT}\ \isavar{sAll}\ {\isacharparenleft}{\kern0pt}{\isasymlambda}\isabound{x}\ \isabound{e}{\isachardot}{\kern0pt}\ \isavar{sPair}\ {\isacharparenleft}{\kern0pt}\isavar{sPair}\ \isabound{x}\ \isabound{x}{\isacharparenright}{\kern0pt}\ {\isacharparenleft}{\kern0pt}\isavar{sPair}\ \isabound{x}\ \isabound{e}{\isacharparenright}{\kern0pt}{\isacharparenright}{\kern0pt}\ {\isacharparenleft}{\kern0pt}\isaconst{kur{\isacharunderscore}{\kern0pt}fo{\isachardot}{\kern0pt}zsx{\isacharunderscore}{\kern0pt}At}\ \isavar{sEq}\ \isavar{sMem}\ \isavar{sAll}\ \isavar{sPair}\ \isavar{sUni}\ \isavar{sSep}\ \isavar{sEmp}\ \isavar{sRep}{\isacharparenright}{\kern0pt}{\isacharparenright}{\kern0pt}\ {\isacharparenleft}{\kern0pt}\isaconst{rga{\isachardot}{\kern0pt}cpSnd}\ \isabound{k}{\isacharparenright}{\kern0pt}{\isacharparenright}{\kern0pt}\ {\isasymlongrightarrow}\ \isavar{ent}\ \isabound{{\isasymDelta}}\ {\isacharparenleft}{\kern0pt}\isaconst{rga{\isachardot}{\kern0pt}cmp}\ {\isacharparenleft}{\kern0pt}\isaconst{rga{\isachardot}{\kern0pt}validChkD}\ \isabound{Dt}{\isacharparenright}{\kern0pt}\ \isactrlbold {\isasymcdot}\ {\isacharparenleft}{\kern0pt}\isactrlbold S\ \isabound{k}{\isacharparenright}{\kern0pt}\ \isactrlbold {\isasymcdot}\ {\isacharparenleft}{\kern0pt}\isactrlbold S\ \isabound{k}{\isacharparenright}{\kern0pt}\ \isactrlbold {\isacharequal}{\kern0pt}\ \isactrlbold n\isaconst{Suc}\ {\isadigit{0}}{\isacharparenright}{\kern0pt}\ {\isasymlongrightarrow}\ \isavar{ent}\ \isabound{{\isasymDelta}}\ {\isacharparenleft}{\kern0pt}\isaconst{fo{\isacharunderscore}{\kern0pt}struct{\isachardot}{\kern0pt}cz{\isacharunderscore}{\kern0pt}NT}\ \isavar{sAll}\ {\isacharparenleft}{\kern0pt}{\isasymlambda}\isabound{x}\ \isabound{e}{\isachardot}{\kern0pt}\ \isavar{sPair}\ {\isacharparenleft}{\kern0pt}\isavar{sPair}\ \isabound{x}\ \isabound{x}{\isacharparenright}{\kern0pt}\ {\isacharparenleft}{\kern0pt}\isavar{sPair}\ \isabound{x}\ \isabound{e}{\isacharparenright}{\kern0pt}{\isacharparenright}{\kern0pt}\ {\isacharparenleft}{\kern0pt}\isaconst{kur{\isacharunderscore}{\kern0pt}fo{\isachardot}{\kern0pt}zsx{\isacharunderscore}{\kern0pt}At}\ \isavar{sEq}\ \isavar{sMem}\ \isavar{sAll}\ \isavar{sPair}\ \isavar{sUni}\ \isavar{sSep}\ \isavar{sEmp}\ \isavar{sRep}{\isacharparenright}{\kern0pt}\ \isactrlbold {\isasymcdot}\ \isaconst{rga{\isachardot}{\kern0pt}cpFst}\ \isabound{k}{\isacharparenright}{\kern0pt}{\isacharsemicolon}{\kern0pt}\ \isavar{E}\ {\isasymin}\ \isaconst{set}\ {\isacharparenleft}{\kern0pt}\isaconst{map}\ \isaconst{rga{\isachardot}{\kern0pt}cz{\isacharunderscore}{\kern0pt}sgIdx}\ \isavar{Xs}{\isacharparenright}{\kern0pt}{\isasymrbrakk}\ {\isasymLongrightarrow}\ {\isasymforall}\isabound{{\isasymDelta}}\ \isabound{k}{\isachardot}{\kern0pt}\ \isaconst{wfcW}\ \isavar{W}\ \isabound{{\isasymDelta}}\ {\isasymlongrightarrow}\ {\isacharparenleft}{\kern0pt}{\isasymforall}\isabound{{\isasymphi}}{\isachardot}{\kern0pt}\ \isavar{ent}\ \isavar{Gk}\ \isabound{{\isasymphi}}\ {\isasymlongrightarrow}\ \isavar{ent}\ \isabound{{\isasymDelta}}\ \isabound{{\isasymphi}}{\isacharparenright}{\kern0pt}\ {\isasymlongrightarrow}\ \isaconst{wft}\ \isabound{k}\ {\isasymlongrightarrow}\ \isavar{ent}\ \isabound{{\isasymDelta}}\ {\isacharparenleft}{\kern0pt}\isabound{k}\ \isactrlbold N{\isacharparenright}{\kern0pt}\ {\isasymlongrightarrow}\ \isavar{ent}\ \isabound{{\isasymDelta}}\ {\isacharparenleft}{\kern0pt}\isaconst{rga{\isachardot}{\kern0pt}cmp}\ \isavar{E}\ \isactrlbold {\isasymcdot}\ \isaconst{rga{\isachardot}{\kern0pt}cpPair}\ {\isacharparenleft}{\kern0pt}\isaconst{rga{\isachardot}{\kern0pt}cpSnd}\ \isabound{k}{\isacharparenright}{\kern0pt}\ {\isacharparenleft}{\kern0pt}\isaconst{rga{\isachardot}{\kern0pt}cpFst}\ {\isacharparenleft}{\kern0pt}\isaconst{rga{\isachardot}{\kern0pt}cpFst}\ \isabound{k}{\isacharparenright}{\kern0pt}{\isacharparenright}{\kern0pt}\ \isactrlbold {\isasymcdot}\ \isaconst{rga{\isachardot}{\kern0pt}cpSnd}\ {\isacharparenleft}{\kern0pt}\isaconst{rga{\isachardot}{\kern0pt}cpFst}\ \isabound{k}{\isacharparenright}{\kern0pt}\ \isactrlbold {\isasymnoteq}\ \isactrlbold {\isadigit{0}}{\isacharparenright}{\kern0pt}\ {\isasymlongrightarrow}\ \isavar{ent}\ \isabound{{\isasymDelta}}\ {\isacharparenleft}{\kern0pt}\isaconst{rga{\isachardot}{\kern0pt}ndAllT}\ {\isacharparenleft}{\kern0pt}\isaconst{fo{\isacharunderscore}{\kern0pt}struct{\isachardot}{\kern0pt}cz{\isacharunderscore}{\kern0pt}NT}\ \isavar{sAll}\ {\isacharparenleft}{\kern0pt}{\isasymlambda}\isabound{x}\ \isabound{e}{\isachardot}{\kern0pt}\ \isavar{sPair}\ {\isacharparenleft}{\kern0pt}\isavar{sPair}\ \isabound{x}\ \isabound{x}{\isacharparenright}{\kern0pt}\ {\isacharparenleft}{\kern0pt}\isavar{sPair}\ \isabound{x}\ \isabound{e}{\isacharparenright}{\kern0pt}{\isacharparenright}{\kern0pt}\ {\isacharparenleft}{\kern0pt}\isaconst{kur{\isacharunderscore}{\kern0pt}fo{\isachardot}{\kern0pt}zsx{\isacharunderscore}{\kern0pt}At}\ \isavar{sEq}\ \isavar{sMem}\ \isavar{sAll}\ \isavar{sPair}\ \isavar{sUni}\ \isavar{sSep}\ \isavar{sEmp}\ \isavar{sRep}{\isacharparenright}{\kern0pt}{\isacharparenright}{\kern0pt}\ {\isacharparenleft}{\kern0pt}\isaconst{rga{\isachardot}{\kern0pt}cpSnd}\ \isabound{k}{\isacharparenright}{\kern0pt}{\isacharparenright}{\kern0pt}\ {\isasymlongrightarrow}\ \isavar{ent}\ \isabound{{\isasymDelta}}\ {\isacharparenleft}{\kern0pt}\isaconst{rga{\isachardot}{\kern0pt}cmp}\ {\isacharparenleft}{\kern0pt}\isaconst{rga{\isachardot}{\kern0pt}validChkD}\ \isavar{Dt}{\isacharparenright}{\kern0pt}\ \isactrlbold {\isasymcdot}\ {\isacharparenleft}{\kern0pt}\isactrlbold S\ \isabound{k}{\isacharparenright}{\kern0pt}\ \isactrlbold {\isasymcdot}\ {\isacharparenleft}{\kern0pt}\isactrlbold S\ \isabound{k}{\isacharparenright}{\kern0pt}\ \isactrlbold {\isacharequal}{\kern0pt}\ \isactrlbold n\isaconst{Suc}\ {\isadigit{0}}{\isacharparenright}{\kern0pt}\ {\isasymlongrightarrow}\ \isavar{ent}\ \isabound{{\isasymDelta}}\ {\isacharparenleft}{\kern0pt}\isaconst{fo{\isacharunderscore}{\kern0pt}struct{\isachardot}{\kern0pt}cz{\isacharunderscore}{\kern0pt}NT}\ \isavar{sAll}\ {\isacharparenleft}{\kern0pt}{\isasymlambda}\isabound{x}\ \isabound{e}{\isachardot}{\kern0pt}\ \isavar{sPair}\ {\isacharparenleft}{\kern0pt}\isavar{sPair}\ \isabound{x}\ \isabound{x}{\isacharparenright}{\kern0pt}\ {\isacharparenleft}{\kern0pt}\isavar{sPair}\ \isabound{x}\ \isabound{e}{\isacharparenright}{\kern0pt}{\isacharparenright}{\kern0pt}\ {\isacharparenleft}{\kern0pt}\isaconst{kur{\isacharunderscore}{\kern0pt}fo{\isachardot}{\kern0pt}zsx{\isacharunderscore}{\kern0pt}At}\ \isavar{sEq}\ \isavar{sMem}\ \isavar{sAll}\ \isavar{sPair}\ \isavar{sUni}\ \isavar{sSep}\ \isavar{sEmp}\ \isavar{sRep}{\isacharparenright}{\kern0pt}\ \isactrlbold {\isasymcdot}\ \isaconst{rga{\isachardot}{\kern0pt}cpFst}\ \isabound{k}{\isacharparenright}{\kern0pt}}%
}%
\SNIP{Hybrids-Paper-Statements:thm:cz-tbl17X-arms+1-0}{%
\isakeywordONE{thm}\isamarkupfalse%
\ cz{\isacharunderscore}{\kern0pt}tbl{\isadigit{1}}{\isadigit{7}}X{\isacharunderscore}{\kern0pt}arms%
\isanewline%
}%
\SNIP{Hybrids-Paper-Statements:thm:cz-tbl17X-arms+1-1}{%
\isa{{\isasymlbrakk}\isaconst{cz{\isacharunderscore}{\kern0pt}zfa}\ \isavar{sS}\ \isavar{sEq}\ \isavar{sMem}\ \isavar{sAll}\ \isavar{W}\ \isavar{HS}\ \isavar{ent}\ \isavar{sPair}\ \isavar{sUni}\ \isavar{sSep}\ \isavar{sEmp}\ \isavar{sRep}\ \isavar{sPow}\ \isavar{sCh}{\isacharsemicolon}{\kern0pt}\ \isavar{E}\ {\isasymin}\ \isaconst{set}\ \isaconst{rga{\isachardot}{\kern0pt}cz{\isacharunderscore}{\kern0pt}tbl{\isadigit{1}}{\isadigit{7}}X}{\isasymrbrakk}\ {\isasymLongrightarrow}\ {\isasymforall}\isabound{{\isasymDelta}}\ \isabound{k}{\isachardot}{\kern0pt}\ \isaconst{wfcW}\ \isavar{W}\ \isabound{{\isasymDelta}}\ {\isasymlongrightarrow}\ {\isacharparenleft}{\kern0pt}{\isasymforall}\isabound{{\isasymphi}}{\isachardot}{\kern0pt}\ \isavar{ent}\ \isavar{Gk}\ \isabound{{\isasymphi}}\ {\isasymlongrightarrow}\ \isavar{ent}\ \isabound{{\isasymDelta}}\ \isabound{{\isasymphi}}{\isacharparenright}{\kern0pt}\ {\isasymlongrightarrow}\ \isaconst{wft}\ \isabound{k}\ {\isasymlongrightarrow}\ \isavar{ent}\ \isabound{{\isasymDelta}}\ {\isacharparenleft}{\kern0pt}\isabound{k}\ \isactrlbold N{\isacharparenright}{\kern0pt}\ {\isasymlongrightarrow}\ \isavar{ent}\ \isabound{{\isasymDelta}}\ {\isacharparenleft}{\kern0pt}\isaconst{rga{\isachardot}{\kern0pt}cmp}\ \isavar{E}\ \isactrlbold {\isasymcdot}\ \isaconst{rga{\isachardot}{\kern0pt}cpPair}\ {\isacharparenleft}{\kern0pt}\isaconst{rga{\isachardot}{\kern0pt}cpSnd}\ \isabound{k}{\isacharparenright}{\kern0pt}\ {\isacharparenleft}{\kern0pt}\isaconst{rga{\isachardot}{\kern0pt}cpFst}\ {\isacharparenleft}{\kern0pt}\isaconst{rga{\isachardot}{\kern0pt}cpFst}\ \isabound{k}{\isacharparenright}{\kern0pt}{\isacharparenright}{\kern0pt}\ \isactrlbold {\isasymcdot}\ \isaconst{rga{\isachardot}{\kern0pt}cpSnd}\ {\isacharparenleft}{\kern0pt}\isaconst{rga{\isachardot}{\kern0pt}cpFst}\ \isabound{k}{\isacharparenright}{\kern0pt}\ \isactrlbold {\isasymnoteq}\ \isactrlbold {\isadigit{0}}{\isacharparenright}{\kern0pt}\ {\isasymlongrightarrow}\ \isavar{ent}\ \isabound{{\isasymDelta}}\ {\isacharparenleft}{\kern0pt}\isaconst{rga{\isachardot}{\kern0pt}ndAllT}\ {\isacharparenleft}{\kern0pt}\isaconst{fo{\isacharunderscore}{\kern0pt}struct{\isachardot}{\kern0pt}cz{\isacharunderscore}{\kern0pt}NT}\ \isavar{sAll}\ {\isacharparenleft}{\kern0pt}{\isasymlambda}\isabound{x}\ \isabound{e}{\isachardot}{\kern0pt}\ \isavar{sPair}\ {\isacharparenleft}{\kern0pt}\isavar{sPair}\ \isabound{x}\ \isabound{x}{\isacharparenright}{\kern0pt}\ {\isacharparenleft}{\kern0pt}\isavar{sPair}\ \isabound{x}\ \isabound{e}{\isacharparenright}{\kern0pt}{\isacharparenright}{\kern0pt}\ {\isacharparenleft}{\kern0pt}\isaconst{kur{\isacharunderscore}{\kern0pt}fo{\isachardot}{\kern0pt}zsx{\isacharunderscore}{\kern0pt}At}\ \isavar{sEq}\ \isavar{sMem}\ \isavar{sAll}\ \isavar{sPair}\ \isavar{sUni}\ \isavar{sSep}\ \isavar{sEmp}\ \isavar{sRep}{\isacharparenright}{\kern0pt}{\isacharparenright}{\kern0pt}\ {\isacharparenleft}{\kern0pt}\isaconst{rga{\isachardot}{\kern0pt}cpSnd}\ \isabound{k}{\isacharparenright}{\kern0pt}{\isacharparenright}{\kern0pt}\ {\isasymlongrightarrow}\ \isavar{ent}\ \isabound{{\isasymDelta}}\ {\isacharparenleft}{\kern0pt}\isaconst{rga{\isachardot}{\kern0pt}cmp}\ {\isacharparenleft}{\kern0pt}\isaconst{rga{\isachardot}{\kern0pt}validChkD}\ \isavar{Dt}{\isacharparenright}{\kern0pt}\ \isactrlbold {\isasymcdot}\ {\isacharparenleft}{\kern0pt}\isactrlbold S\ \isabound{k}{\isacharparenright}{\kern0pt}\ \isactrlbold {\isasymcdot}\ {\isacharparenleft}{\kern0pt}\isactrlbold S\ \isabound{k}{\isacharparenright}{\kern0pt}\ \isactrlbold {\isacharequal}{\kern0pt}\ \isactrlbold n\isaconst{Suc}\ {\isadigit{0}}{\isacharparenright}{\kern0pt}\ {\isasymlongrightarrow}\ \isavar{ent}\ \isabound{{\isasymDelta}}\ {\isacharparenleft}{\kern0pt}\isaconst{fo{\isacharunderscore}{\kern0pt}struct{\isachardot}{\kern0pt}cz{\isacharunderscore}{\kern0pt}NT}\ \isavar{sAll}\ {\isacharparenleft}{\kern0pt}{\isasymlambda}\isabound{x}\ \isabound{e}{\isachardot}{\kern0pt}\ \isavar{sPair}\ {\isacharparenleft}{\kern0pt}\isavar{sPair}\ \isabound{x}\ \isabound{x}{\isacharparenright}{\kern0pt}\ {\isacharparenleft}{\kern0pt}\isavar{sPair}\ \isabound{x}\ \isabound{e}{\isacharparenright}{\kern0pt}{\isacharparenright}{\kern0pt}\ {\isacharparenleft}{\kern0pt}\isaconst{kur{\isacharunderscore}{\kern0pt}fo{\isachardot}{\kern0pt}zsx{\isacharunderscore}{\kern0pt}At}\ \isavar{sEq}\ \isavar{sMem}\ \isavar{sAll}\ \isavar{sPair}\ \isavar{sUni}\ \isavar{sSep}\ \isavar{sEmp}\ \isavar{sRep}{\isacharparenright}{\kern0pt}\ \isactrlbold {\isasymcdot}\ \isaconst{rga{\isachardot}{\kern0pt}cpFst}\ \isabound{k}{\isacharparenright}{\kern0pt}}%
}%
\SNIP{Hybrids-Paper-Statements:thm:cz-tblFinX-arms+1-0}{%
\isakeywordONE{thm}\isamarkupfalse%
\ cz{\isacharunderscore}{\kern0pt}tblFinX{\isacharunderscore}{\kern0pt}arms%
\isanewline%
}%
\SNIP{Hybrids-Paper-Statements:thm:cz-tblFinX-arms+1-1}{%
\isa{{\isasymlbrakk}\isaconst{cz{\isacharunderscore}{\kern0pt}zfa}\ \isavar{sS}\ \isavar{sEq}\ \isavar{sMem}\ \isavar{sAll}\ \isavar{W}\ \isavar{HS}\ \isavar{ent}\ \isavar{sPair}\ \isavar{sUni}\ \isavar{sSep}\ \isavar{sEmp}\ \isavar{sRep}\ \isavar{sPow}\ \isavar{sCh}{\isacharsemicolon}{\kern0pt}\ \isavar{E}\ {\isasymin}\ \isaconst{set}\ {\isacharparenleft}{\kern0pt}{\isacharparenleft}{\kern0pt}\isaconst{rga{\isachardot}{\kern0pt}cz{\isacharunderscore}{\kern0pt}tbl{\isadigit{1}}{\isadigit{7}}X}\ {\isacharat}{\kern0pt}\ \isaconst{rga{\isachardot}{\kern0pt}cz{\isacharunderscore}{\kern0pt}axBlkFX}{\isacharparenright}{\kern0pt}\ {\isacharat}{\kern0pt}\ {\isacharbrackleft}{\kern0pt}\isaconst{rga{\isachardot}{\kern0pt}cz{\isacharunderscore}{\kern0pt}axIdx}\ {\isacharparenleft}{\kern0pt}\isaconst{zf{\isacharunderscore}{\kern0pt}syntax{\isachardot}{\kern0pt}zf{\isacharunderscore}{\kern0pt}ac}\ {\isasymlbrace}\isaconst{roNot}{\isasymrbrace}\ {\isasymlbrace}\isaconst{roOr}{\isasymrbrace}\ {\isasymlbrace}\isaconst{roEq}{\isasymrbrace}\ {\isadigit{1}}{\isadigit{0}}\ {\isadigit{1}}{\isadigit{1}}{\isacharparenright}{\kern0pt}{\isacharbrackright}{\kern0pt}{\isacharparenright}{\kern0pt}{\isasymrbrakk}\ {\isasymLongrightarrow}\ {\isasymforall}\isabound{{\isasymDelta}}\ \isabound{k}{\isachardot}{\kern0pt}\ \isaconst{wfcW}\ \isavar{W}\ \isabound{{\isasymDelta}}\ {\isasymlongrightarrow}\ {\isacharparenleft}{\kern0pt}{\isasymforall}\isabound{{\isasymphi}}{\isachardot}{\kern0pt}\ \isavar{ent}\ \isavar{Gk}\ \isabound{{\isasymphi}}\ {\isasymlongrightarrow}\ \isavar{ent}\ \isabound{{\isasymDelta}}\ \isabound{{\isasymphi}}{\isacharparenright}{\kern0pt}\ {\isasymlongrightarrow}\ \isaconst{wft}\ \isabound{k}\ {\isasymlongrightarrow}\ \isavar{ent}\ \isabound{{\isasymDelta}}\ {\isacharparenleft}{\kern0pt}\isabound{k}\ \isactrlbold N{\isacharparenright}{\kern0pt}\ {\isasymlongrightarrow}\ \isavar{ent}\ \isabound{{\isasymDelta}}\ {\isacharparenleft}{\kern0pt}\isaconst{rga{\isachardot}{\kern0pt}cmp}\ \isavar{E}\ \isactrlbold {\isasymcdot}\ \isaconst{rga{\isachardot}{\kern0pt}cpPair}\ {\isacharparenleft}{\kern0pt}\isaconst{rga{\isachardot}{\kern0pt}cpSnd}\ \isabound{k}{\isacharparenright}{\kern0pt}\ {\isacharparenleft}{\kern0pt}\isaconst{rga{\isachardot}{\kern0pt}cpFst}\ {\isacharparenleft}{\kern0pt}\isaconst{rga{\isachardot}{\kern0pt}cpFst}\ \isabound{k}{\isacharparenright}{\kern0pt}{\isacharparenright}{\kern0pt}\ \isactrlbold {\isasymcdot}\ \isaconst{rga{\isachardot}{\kern0pt}cpSnd}\ {\isacharparenleft}{\kern0pt}\isaconst{rga{\isachardot}{\kern0pt}cpFst}\ \isabound{k}{\isacharparenright}{\kern0pt}\ \isactrlbold {\isasymnoteq}\ \isactrlbold {\isadigit{0}}{\isacharparenright}{\kern0pt}\ {\isasymlongrightarrow}\ \isavar{ent}\ \isabound{{\isasymDelta}}\ {\isacharparenleft}{\kern0pt}\isaconst{rga{\isachardot}{\kern0pt}ndAllT}\ {\isacharparenleft}{\kern0pt}\isaconst{fo{\isacharunderscore}{\kern0pt}struct{\isachardot}{\kern0pt}cz{\isacharunderscore}{\kern0pt}NT}\ \isavar{sAll}\ {\isacharparenleft}{\kern0pt}{\isasymlambda}\isabound{x}\ \isabound{e}{\isachardot}{\kern0pt}\ \isavar{sPair}\ {\isacharparenleft}{\kern0pt}\isavar{sPair}\ \isabound{x}\ \isabound{x}{\isacharparenright}{\kern0pt}\ {\isacharparenleft}{\kern0pt}\isavar{sPair}\ \isabound{x}\ \isabound{e}{\isacharparenright}{\kern0pt}{\isacharparenright}{\kern0pt}\ {\isacharparenleft}{\kern0pt}\isaconst{kur{\isacharunderscore}{\kern0pt}fo{\isachardot}{\kern0pt}zsx{\isacharunderscore}{\kern0pt}At}\ \isavar{sEq}\ \isavar{sMem}\ \isavar{sAll}\ \isavar{sPair}\ \isavar{sUni}\ \isavar{sSep}\ \isavar{sEmp}\ \isavar{sRep}{\isacharparenright}{\kern0pt}{\isacharparenright}{\kern0pt}\ {\isacharparenleft}{\kern0pt}\isaconst{rga{\isachardot}{\kern0pt}cpSnd}\ \isabound{k}{\isacharparenright}{\kern0pt}{\isacharparenright}{\kern0pt}\ {\isasymlongrightarrow}\ \isavar{ent}\ \isabound{{\isasymDelta}}\ {\isacharparenleft}{\kern0pt}\isaconst{rga{\isachardot}{\kern0pt}cmp}\ {\isacharparenleft}{\kern0pt}\isaconst{rga{\isachardot}{\kern0pt}validChkD}\ \isavar{Dt}{\isacharparenright}{\kern0pt}\ \isactrlbold {\isasymcdot}\ {\isacharparenleft}{\kern0pt}\isactrlbold S\ \isabound{k}{\isacharparenright}{\kern0pt}\ \isactrlbold {\isasymcdot}\ {\isacharparenleft}{\kern0pt}\isactrlbold S\ \isabound{k}{\isacharparenright}{\kern0pt}\ \isactrlbold {\isacharequal}{\kern0pt}\ \isactrlbold n\isaconst{Suc}\ {\isadigit{0}}{\isacharparenright}{\kern0pt}\ {\isasymlongrightarrow}\ \isavar{ent}\ \isabound{{\isasymDelta}}\ {\isacharparenleft}{\kern0pt}\isaconst{fo{\isacharunderscore}{\kern0pt}struct{\isachardot}{\kern0pt}cz{\isacharunderscore}{\kern0pt}NT}\ \isavar{sAll}\ {\isacharparenleft}{\kern0pt}{\isasymlambda}\isabound{x}\ \isabound{e}{\isachardot}{\kern0pt}\ \isavar{sPair}\ {\isacharparenleft}{\kern0pt}\isavar{sPair}\ \isabound{x}\ \isabound{x}{\isacharparenright}{\kern0pt}\ {\isacharparenleft}{\kern0pt}\isavar{sPair}\ \isabound{x}\ \isabound{e}{\isacharparenright}{\kern0pt}{\isacharparenright}{\kern0pt}\ {\isacharparenleft}{\kern0pt}\isaconst{kur{\isacharunderscore}{\kern0pt}fo{\isachardot}{\kern0pt}zsx{\isacharunderscore}{\kern0pt}At}\ \isavar{sEq}\ \isavar{sMem}\ \isavar{sAll}\ \isavar{sPair}\ \isavar{sUni}\ \isavar{sSep}\ \isavar{sEmp}\ \isavar{sRep}{\isacharparenright}{\kern0pt}\ \isactrlbold {\isasymcdot}\ \isaconst{rga{\isachardot}{\kern0pt}cpFst}\ \isabound{k}{\isacharparenright}{\kern0pt}}%
}%
\SNIP{Hybrids-Paper-Statements:thm:gtgc-arms-fin+1-0}{%
\isakeywordONE{thm}\isamarkupfalse%
\ gtgc{\isacharunderscore}{\kern0pt}arms{\isacharunderscore}{\kern0pt}fin%
\isanewline%
}%
\SNIP{Hybrids-Paper-Statements:thm:gtgc-arms-fin+1-1}{%
\isa{{\isasymlbrakk}\isaconst{cz{\isacharunderscore}{\kern0pt}zfa}\ \isavar{sS}\ \isavar{sEq}\ \isavar{sMem}\ \isavar{sAll}\ \isavar{W}\ \isavar{HS}\ \isavar{ent}\ \isavar{sPair}\ \isavar{sUni}\ \isavar{sSep}\ \isavar{sEmp}\ \isavar{sRep}\ \isavar{sPow}\ \isavar{sCh}{\isacharsemicolon}{\kern0pt}\ {\isasymAnd}\isabound{{\isasymDelta}}{\isachardot}{\kern0pt}\ \isaconst{wfcW}\ \isavar{W}\ \isabound{{\isasymDelta}}\ {\isasymLongrightarrow}\ \isavar{ent}\ \isabound{{\isasymDelta}}\ {\isacharparenleft}{\kern0pt}\isaconst{gset{\isacharunderscore}{\kern0pt}ops{\isachardot}{\kern0pt}gz{\isacharunderscore}{\kern0pt}tr}\ \isavar{sEq}\ \isavar{sMem}\ \isavar{sAll}\ {\isacharparenleft}{\kern0pt}\isaconst{zf{\isacharunderscore}{\kern0pt}syntax{\isachardot}{\kern0pt}zf{\isacharunderscore}{\kern0pt}inf}\ {\isasymlbrace}\isaconst{roNot}{\isasymrbrace}\ {\isasymlbrace}\isaconst{roOr}{\isasymrbrace}\ {\isasymlbrace}\isaconst{roEq}{\isasymrbrace}\ {\isadigit{1}}{\isadigit{0}}\ {\isadigit{1}}{\isadigit{1}}{\isacharparenright}{\kern0pt}{\isacharparenright}{\kern0pt}{\isacharsemicolon}{\kern0pt}\ {\isasymAnd}\isabound{{\isasymphi}}{\isachardot}{\kern0pt}\ \isabound{{\isasymphi}}\ {\isasymin}\ \isaconst{set}\ \isavar{Ps}\ {\isasymLongrightarrow}\ \isaconst{zf{\isacharunderscore}{\kern0pt}syntax{\isachardot}{\kern0pt}zz{\isacharunderscore}{\kern0pt}zwf}\ {\isasymlbrace}\isaconst{roNot}{\isasymrbrace}\ {\isasymlbrace}\isaconst{roOr}{\isasymrbrace}\ {\isasymlbrace}\isaconst{roEq}{\isasymrbrace}\ {\isadigit{1}}{\isadigit{0}}\ {\isadigit{1}}{\isadigit{1}}\ \isabound{{\isasymphi}}\ {\isasymand}\ \isaconst{Syntax{\isacharunderscore}{\kern0pt}Term{\isachardot}{\kern0pt}closed}\ \isabound{{\isasymphi}}\ {\isasymand}\ {\isacharparenleft}{\kern0pt}{\isasymforall}\isabound{{\isasymDelta}}{\isachardot}{\kern0pt}\ \isaconst{wfcW}\ \isavar{W}\ \isabound{{\isasymDelta}}\ {\isasymlongrightarrow}\ \isavar{ent}\ \isabound{{\isasymDelta}}\ {\isacharparenleft}{\kern0pt}\isaconst{gset{\isacharunderscore}{\kern0pt}ops{\isachardot}{\kern0pt}gz{\isacharunderscore}{\kern0pt}tr}\ \isavar{sEq}\ \isavar{sMem}\ \isavar{sAll}\ \isabound{{\isasymphi}}{\isacharparenright}{\kern0pt}{\isacharparenright}{\kern0pt}{\isacharsemicolon}{\kern0pt}\ \isavar{E}\ {\isasymin}\ \isaconst{set}\ {\isacharparenleft}{\kern0pt}{\isacharparenleft}{\kern0pt}{\isacharparenleft}{\kern0pt}\isaconst{rga{\isachardot}{\kern0pt}cz{\isacharunderscore}{\kern0pt}tbl{\isadigit{1}}{\isadigit{7}}X}\ {\isacharat}{\kern0pt}\ \isaconst{rga{\isachardot}{\kern0pt}cz{\isacharunderscore}{\kern0pt}axBlkX}{\isacharparenright}{\kern0pt}\ {\isacharat}{\kern0pt}\ {\isacharbrackleft}{\kern0pt}\isaconst{rga{\isachardot}{\kern0pt}cz{\isacharunderscore}{\kern0pt}axIdx}\ {\isacharparenleft}{\kern0pt}\isaconst{zf{\isacharunderscore}{\kern0pt}syntax{\isachardot}{\kern0pt}zf{\isacharunderscore}{\kern0pt}ac}\ {\isasymlbrace}\isaconst{roNot}{\isasymrbrace}\ {\isasymlbrace}\isaconst{roOr}{\isasymrbrace}\ {\isasymlbrace}\isaconst{roEq}{\isasymrbrace}\ {\isadigit{1}}{\isadigit{0}}\ {\isadigit{1}}{\isadigit{1}}{\isacharparenright}{\kern0pt}{\isacharbrackright}{\kern0pt}{\isacharparenright}{\kern0pt}\ {\isacharat}{\kern0pt}\ \isaconst{map}\ \isaconst{rga{\isachardot}{\kern0pt}cz{\isacharunderscore}{\kern0pt}axIdx}\ \isavar{Ps}{\isacharparenright}{\kern0pt}{\isasymrbrakk}\ {\isasymLongrightarrow}\ {\isasymforall}\isabound{{\isasymDelta}}\ \isabound{k}{\isachardot}{\kern0pt}\ \isaconst{wfcW}\ \isavar{W}\ \isabound{{\isasymDelta}}\ {\isasymlongrightarrow}\ {\isacharparenleft}{\kern0pt}{\isasymforall}\isabound{{\isasymphi}}{\isachardot}{\kern0pt}\ \isavar{ent}\ \isavar{Gk}\ \isabound{{\isasymphi}}\ {\isasymlongrightarrow}\ \isavar{ent}\ \isabound{{\isasymDelta}}\ \isabound{{\isasymphi}}{\isacharparenright}{\kern0pt}\ {\isasymlongrightarrow}\ \isaconst{wft}\ \isabound{k}\ {\isasymlongrightarrow}\ \isavar{ent}\ \isabound{{\isasymDelta}}\ {\isacharparenleft}{\kern0pt}\isabound{k}\ \isactrlbold N{\isacharparenright}{\kern0pt}\ {\isasymlongrightarrow}\ \isavar{ent}\ \isabound{{\isasymDelta}}\ {\isacharparenleft}{\kern0pt}\isaconst{rga{\isachardot}{\kern0pt}cmp}\ \isavar{E}\ \isactrlbold {\isasymcdot}\ \isaconst{rga{\isachardot}{\kern0pt}cpPair}\ {\isacharparenleft}{\kern0pt}\isaconst{rga{\isachardot}{\kern0pt}cpSnd}\ \isabound{k}{\isacharparenright}{\kern0pt}\ {\isacharparenleft}{\kern0pt}\isaconst{rga{\isachardot}{\kern0pt}cpFst}\ {\isacharparenleft}{\kern0pt}\isaconst{rga{\isachardot}{\kern0pt}cpFst}\ \isabound{k}{\isacharparenright}{\kern0pt}{\isacharparenright}{\kern0pt}\ \isactrlbold {\isasymcdot}\ \isaconst{rga{\isachardot}{\kern0pt}cpSnd}\ {\isacharparenleft}{\kern0pt}\isaconst{rga{\isachardot}{\kern0pt}cpFst}\ \isabound{k}{\isacharparenright}{\kern0pt}\ \isactrlbold {\isasymnoteq}\ \isactrlbold {\isadigit{0}}{\isacharparenright}{\kern0pt}\ {\isasymlongrightarrow}\ \isavar{ent}\ \isabound{{\isasymDelta}}\ {\isacharparenleft}{\kern0pt}\isaconst{rga{\isachardot}{\kern0pt}ndAllT}\ {\isacharparenleft}{\kern0pt}\isaconst{fo{\isacharunderscore}{\kern0pt}struct{\isachardot}{\kern0pt}cz{\isacharunderscore}{\kern0pt}NT}\ \isavar{sAll}\ {\isacharparenleft}{\kern0pt}{\isasymlambda}\isabound{x}\ \isabound{e}{\isachardot}{\kern0pt}\ \isavar{sPair}\ {\isacharparenleft}{\kern0pt}\isavar{sPair}\ \isabound{x}\ \isabound{x}{\isacharparenright}{\kern0pt}\ {\isacharparenleft}{\kern0pt}\isavar{sPair}\ \isabound{x}\ \isabound{e}{\isacharparenright}{\kern0pt}{\isacharparenright}{\kern0pt}\ {\isacharparenleft}{\kern0pt}\isaconst{kur{\isacharunderscore}{\kern0pt}fo{\isachardot}{\kern0pt}zsx{\isacharunderscore}{\kern0pt}At}\ \isavar{sEq}\ \isavar{sMem}\ \isavar{sAll}\ \isavar{sPair}\ \isavar{sUni}\ \isavar{sSep}\ \isavar{sEmp}\ \isavar{sRep}{\isacharparenright}{\kern0pt}{\isacharparenright}{\kern0pt}\ {\isacharparenleft}{\kern0pt}\isaconst{rga{\isachardot}{\kern0pt}cpSnd}\ \isabound{k}{\isacharparenright}{\kern0pt}{\isacharparenright}{\kern0pt}\ {\isasymlongrightarrow}\ \isavar{ent}\ \isabound{{\isasymDelta}}\ {\isacharparenleft}{\kern0pt}\isaconst{rga{\isachardot}{\kern0pt}cmp}\ {\isacharparenleft}{\kern0pt}\isaconst{rga{\isachardot}{\kern0pt}validChkD}\ \isavar{Dt}{\isacharparenright}{\kern0pt}\ \isactrlbold {\isasymcdot}\ {\isacharparenleft}{\kern0pt}\isactrlbold S\ \isabound{k}{\isacharparenright}{\kern0pt}\ \isactrlbold {\isasymcdot}\ {\isacharparenleft}{\kern0pt}\isactrlbold S\ \isabound{k}{\isacharparenright}{\kern0pt}\ \isactrlbold {\isacharequal}{\kern0pt}\ \isactrlbold n\isaconst{Suc}\ {\isadigit{0}}{\isacharparenright}{\kern0pt}\ {\isasymlongrightarrow}\ \isavar{ent}\ \isabound{{\isasymDelta}}\ {\isacharparenleft}{\kern0pt}\isaconst{fo{\isacharunderscore}{\kern0pt}struct{\isachardot}{\kern0pt}cz{\isacharunderscore}{\kern0pt}NT}\ \isavar{sAll}\ {\isacharparenleft}{\kern0pt}{\isasymlambda}\isabound{x}\ \isabound{e}{\isachardot}{\kern0pt}\ \isavar{sPair}\ {\isacharparenleft}{\kern0pt}\isavar{sPair}\ \isabound{x}\ \isabound{x}{\isacharparenright}{\kern0pt}\ {\isacharparenleft}{\kern0pt}\isavar{sPair}\ \isabound{x}\ \isabound{e}{\isacharparenright}{\kern0pt}{\isacharparenright}{\kern0pt}\ {\isacharparenleft}{\kern0pt}\isaconst{kur{\isacharunderscore}{\kern0pt}fo{\isachardot}{\kern0pt}zsx{\isacharunderscore}{\kern0pt}At}\ \isavar{sEq}\ \isavar{sMem}\ \isavar{sAll}\ \isavar{sPair}\ \isavar{sUni}\ \isavar{sSep}\ \isavar{sEmp}\ \isavar{sRep}{\isacharparenright}{\kern0pt}\ \isactrlbold {\isasymcdot}\ \isaconst{rga{\isachardot}{\kern0pt}cpFst}\ \isabound{k}{\isacharparenright}{\kern0pt}}%
}%
\SNIP{Hybrids-Paper-Statements:context:kur-fo-nind+1-0}{%
\isakeywordONE{context}\isamarkupfalse%
\ kur{\isacharunderscore}{\kern0pt}fo{\isacharunderscore}{\kern0pt}nind%
}%
\SNIP{Hybrids-Paper-Statements:thm:cz-arm-axC+1-0}{%
\isakeywordONE{thm}\isamarkupfalse%
\ cz{\isacharunderscore}{\kern0pt}arm{\isacharunderscore}{\kern0pt}axC%
\isanewline%
}%
\SNIP{Hybrids-Paper-Statements:thm:cz-arm-axC+1-1}{%
\isa{{\isasymlbrakk}\isaconst{kur{\isacharunderscore}{\kern0pt}fo{\isacharunderscore}{\kern0pt}nind}\ \isavar{sS}\ \isavar{sEq}\ \isavar{sMem}\ \isavar{sAll}\ \isavar{W}\ \isavar{HS}\ \isavar{ent}\ \isavar{sPair}\ \isavar{sUni}\ \isavar{sSep}\ \isavar{sEmp}\ \isavar{sRep}{\isacharsemicolon}{\kern0pt}\ \isaconst{zf{\isacharunderscore}{\kern0pt}syntax{\isachardot}{\kern0pt}zz{\isacharunderscore}{\kern0pt}zwf}\ {\isasymlbrace}\isaconst{roNot}{\isasymrbrace}\ {\isasymlbrace}\isaconst{roOr}{\isasymrbrace}\ {\isasymlbrace}\isaconst{roEq}{\isasymrbrace}\ {\isadigit{1}}{\isadigit{0}}\ {\isadigit{1}}{\isadigit{1}}\ \isavar{{\isasymphi}}{\isacharsemicolon}{\kern0pt}\ \isaconst{Syntax{\isacharunderscore}{\kern0pt}Term{\isachardot}{\kern0pt}closed}\ \isavar{{\isasymphi}}{\isacharsemicolon}{\kern0pt}\ {\isasymAnd}\isabound{{\isasymDelta}}{\isachardot}{\kern0pt}\ \isaconst{wfcW}\ \isavar{W}\ \isabound{{\isasymDelta}}\ {\isasymLongrightarrow}\ \isavar{ent}\ \isabound{{\isasymDelta}}\ {\isacharparenleft}{\kern0pt}\isaconst{gset{\isacharunderscore}{\kern0pt}ops{\isachardot}{\kern0pt}gz{\isacharunderscore}{\kern0pt}tr}\ \isavar{sEq}\ \isavar{sMem}\ \isavar{sAll}\ \isavar{{\isasymphi}}{\isacharparenright}{\kern0pt}{\isasymrbrakk}\ {\isasymLongrightarrow}\ {\isasymforall}\isabound{{\isasymDelta}}\ \isabound{k}{\isachardot}{\kern0pt}\ \isaconst{wfcW}\ \isavar{W}\ \isabound{{\isasymDelta}}\ {\isasymlongrightarrow}\ {\isacharparenleft}{\kern0pt}{\isasymforall}\isabound{{\isasymphi}}{\isachardot}{\kern0pt}\ \isavar{ent}\ \isavar{Gk}\ \isabound{{\isasymphi}}\ {\isasymlongrightarrow}\ \isavar{ent}\ \isabound{{\isasymDelta}}\ \isabound{{\isasymphi}}{\isacharparenright}{\kern0pt}\ {\isasymlongrightarrow}\ \isaconst{wft}\ \isabound{k}\ {\isasymlongrightarrow}\ \isavar{ent}\ \isabound{{\isasymDelta}}\ {\isacharparenleft}{\kern0pt}\isabound{k}\ \isactrlbold N{\isacharparenright}{\kern0pt}\ {\isasymlongrightarrow}\ \isavar{ent}\ \isabound{{\isasymDelta}}\ {\isacharparenleft}{\kern0pt}\isaconst{rga{\isachardot}{\kern0pt}cmp}\ {\isacharparenleft}{\kern0pt}\isaconst{rga{\isachardot}{\kern0pt}cz{\isacharunderscore}{\kern0pt}axIdx}\ \isavar{{\isasymphi}}{\isacharparenright}{\kern0pt}\ \isactrlbold {\isasymcdot}\ \isaconst{rga{\isachardot}{\kern0pt}cpPair}\ {\isacharparenleft}{\kern0pt}\isaconst{rga{\isachardot}{\kern0pt}cpSnd}\ \isabound{k}{\isacharparenright}{\kern0pt}\ {\isacharparenleft}{\kern0pt}\isaconst{rga{\isachardot}{\kern0pt}cpFst}\ {\isacharparenleft}{\kern0pt}\isaconst{rga{\isachardot}{\kern0pt}cpFst}\ \isabound{k}{\isacharparenright}{\kern0pt}{\isacharparenright}{\kern0pt}\ \isactrlbold {\isasymcdot}\ \isaconst{rga{\isachardot}{\kern0pt}cpSnd}\ {\isacharparenleft}{\kern0pt}\isaconst{rga{\isachardot}{\kern0pt}cpFst}\ \isabound{k}{\isacharparenright}{\kern0pt}\ \isactrlbold {\isasymnoteq}\ \isactrlbold {\isadigit{0}}{\isacharparenright}{\kern0pt}\ {\isasymlongrightarrow}\ \isavar{ent}\ \isabound{{\isasymDelta}}\ {\isacharparenleft}{\kern0pt}\isaconst{rga{\isachardot}{\kern0pt}ndAllT}\ {\isacharparenleft}{\kern0pt}\isaconst{fo{\isacharunderscore}{\kern0pt}struct{\isachardot}{\kern0pt}cz{\isacharunderscore}{\kern0pt}NT}\ \isavar{sAll}\ {\isacharparenleft}{\kern0pt}{\isasymlambda}\isabound{x}\ \isabound{e}{\isachardot}{\kern0pt}\ \isavar{sPair}\ {\isacharparenleft}{\kern0pt}\isavar{sPair}\ \isabound{x}\ \isabound{x}{\isacharparenright}{\kern0pt}\ {\isacharparenleft}{\kern0pt}\isavar{sPair}\ \isabound{x}\ \isabound{e}{\isacharparenright}{\kern0pt}{\isacharparenright}{\kern0pt}\ {\isacharparenleft}{\kern0pt}\isaconst{kur{\isacharunderscore}{\kern0pt}fo{\isachardot}{\kern0pt}zsx{\isacharunderscore}{\kern0pt}At}\ \isavar{sEq}\ \isavar{sMem}\ \isavar{sAll}\ \isavar{sPair}\ \isavar{sUni}\ \isavar{sSep}\ \isavar{sEmp}\ \isavar{sRep}{\isacharparenright}{\kern0pt}{\isacharparenright}{\kern0pt}\ {\isacharparenleft}{\kern0pt}\isaconst{rga{\isachardot}{\kern0pt}cpSnd}\ \isabound{k}{\isacharparenright}{\kern0pt}{\isacharparenright}{\kern0pt}\ {\isasymlongrightarrow}\ \isavar{ent}\ \isabound{{\isasymDelta}}\ {\isacharparenleft}{\kern0pt}\isaconst{rga{\isachardot}{\kern0pt}cmp}\ {\isacharparenleft}{\kern0pt}\isaconst{rga{\isachardot}{\kern0pt}validChkD}\ \isavar{Dt}{\isacharparenright}{\kern0pt}\ \isactrlbold {\isasymcdot}\ {\isacharparenleft}{\kern0pt}\isactrlbold S\ \isabound{k}{\isacharparenright}{\kern0pt}\ \isactrlbold {\isasymcdot}\ {\isacharparenleft}{\kern0pt}\isactrlbold S\ \isabound{k}{\isacharparenright}{\kern0pt}\ \isactrlbold {\isacharequal}{\kern0pt}\ \isactrlbold n\isaconst{Suc}\ {\isadigit{0}}{\isacharparenright}{\kern0pt}\ {\isasymlongrightarrow}\ \isavar{ent}\ \isabound{{\isasymDelta}}\ {\isacharparenleft}{\kern0pt}\isaconst{fo{\isacharunderscore}{\kern0pt}struct{\isachardot}{\kern0pt}cz{\isacharunderscore}{\kern0pt}NT}\ \isavar{sAll}\ {\isacharparenleft}{\kern0pt}{\isasymlambda}\isabound{x}\ \isabound{e}{\isachardot}{\kern0pt}\ \isavar{sPair}\ {\isacharparenleft}{\kern0pt}\isavar{sPair}\ \isabound{x}\ \isabound{x}{\isacharparenright}{\kern0pt}\ {\isacharparenleft}{\kern0pt}\isavar{sPair}\ \isabound{x}\ \isabound{e}{\isacharparenright}{\kern0pt}{\isacharparenright}{\kern0pt}\ {\isacharparenleft}{\kern0pt}\isaconst{kur{\isacharunderscore}{\kern0pt}fo{\isachardot}{\kern0pt}zsx{\isacharunderscore}{\kern0pt}At}\ \isavar{sEq}\ \isavar{sMem}\ \isavar{sAll}\ \isavar{sPair}\ \isavar{sUni}\ \isavar{sSep}\ \isavar{sEmp}\ \isavar{sRep}{\isacharparenright}{\kern0pt}\ \isactrlbold {\isasymcdot}\ \isaconst{rga{\isachardot}{\kern0pt}cpFst}\ \isabound{k}{\isacharparenright}{\kern0pt}}%
}%
\SNIP{Hybrids-Paper-Statements:thm:cz-arm-axSep+1-0}{%
\isakeywordONE{thm}\isamarkupfalse%
\ cz{\isacharunderscore}{\kern0pt}arm{\isacharunderscore}{\kern0pt}axSep%
\isanewline%
}%
\SNIP{Hybrids-Paper-Statements:thm:cz-arm-axSep+1-1}{%
\isa{\isaconst{kur{\isacharunderscore}{\kern0pt}fo{\isacharunderscore}{\kern0pt}nind}\ \isavar{sS}\ \isavar{sEq}\ \isavar{sMem}\ \isavar{sAll}\ \isavar{W}\ \isavar{HS}\ \isavar{ent}\ \isavar{sPair}\ \isavar{sUni}\ \isavar{sSep}\ \isavar{sEmp}\ \isavar{sRep}\ {\isasymLongrightarrow}\ {\isasymforall}\isabound{{\isasymDelta}}\ \isabound{k}{\isachardot}{\kern0pt}\ \isaconst{wfcW}\ \isavar{W}\ \isabound{{\isasymDelta}}\ {\isasymlongrightarrow}\ {\isacharparenleft}{\kern0pt}{\isasymforall}\isabound{{\isasymphi}}{\isachardot}{\kern0pt}\ \isavar{ent}\ \isavar{Gk}\ \isabound{{\isasymphi}}\ {\isasymlongrightarrow}\ \isavar{ent}\ \isabound{{\isasymDelta}}\ \isabound{{\isasymphi}}{\isacharparenright}{\kern0pt}\ {\isasymlongrightarrow}\ \isaconst{wft}\ \isabound{k}\ {\isasymlongrightarrow}\ \isavar{ent}\ \isabound{{\isasymDelta}}\ {\isacharparenleft}{\kern0pt}\isabound{k}\ \isactrlbold N{\isacharparenright}{\kern0pt}\ {\isasymlongrightarrow}\ \isavar{ent}\ \isabound{{\isasymDelta}}\ {\isacharparenleft}{\kern0pt}\isaconst{rga{\isachardot}{\kern0pt}cmp}\ \isaconst{rga{\isachardot}{\kern0pt}cz{\isacharunderscore}{\kern0pt}axSepIdx}\ \isactrlbold {\isasymcdot}\ \isaconst{rga{\isachardot}{\kern0pt}cpPair}\ {\isacharparenleft}{\kern0pt}\isaconst{rga{\isachardot}{\kern0pt}cpSnd}\ \isabound{k}{\isacharparenright}{\kern0pt}\ {\isacharparenleft}{\kern0pt}\isaconst{rga{\isachardot}{\kern0pt}cpFst}\ {\isacharparenleft}{\kern0pt}\isaconst{rga{\isachardot}{\kern0pt}cpFst}\ \isabound{k}{\isacharparenright}{\kern0pt}{\isacharparenright}{\kern0pt}\ \isactrlbold {\isasymcdot}\ \isaconst{rga{\isachardot}{\kern0pt}cpSnd}\ {\isacharparenleft}{\kern0pt}\isaconst{rga{\isachardot}{\kern0pt}cpFst}\ \isabound{k}{\isacharparenright}{\kern0pt}\ \isactrlbold {\isasymnoteq}\ \isactrlbold {\isadigit{0}}{\isacharparenright}{\kern0pt}\ {\isasymlongrightarrow}\ \isavar{ent}\ \isabound{{\isasymDelta}}\ {\isacharparenleft}{\kern0pt}\isaconst{rga{\isachardot}{\kern0pt}ndAllT}\ {\isacharparenleft}{\kern0pt}\isaconst{fo{\isacharunderscore}{\kern0pt}struct{\isachardot}{\kern0pt}cz{\isacharunderscore}{\kern0pt}NT}\ \isavar{sAll}\ {\isacharparenleft}{\kern0pt}{\isasymlambda}\isabound{x}\ \isabound{e}{\isachardot}{\kern0pt}\ \isavar{sPair}\ {\isacharparenleft}{\kern0pt}\isavar{sPair}\ \isabound{x}\ \isabound{x}{\isacharparenright}{\kern0pt}\ {\isacharparenleft}{\kern0pt}\isavar{sPair}\ \isabound{x}\ \isabound{e}{\isacharparenright}{\kern0pt}{\isacharparenright}{\kern0pt}\ {\isacharparenleft}{\kern0pt}\isaconst{kur{\isacharunderscore}{\kern0pt}fo{\isachardot}{\kern0pt}zsx{\isacharunderscore}{\kern0pt}At}\ \isavar{sEq}\ \isavar{sMem}\ \isavar{sAll}\ \isavar{sPair}\ \isavar{sUni}\ \isavar{sSep}\ \isavar{sEmp}\ \isavar{sRep}{\isacharparenright}{\kern0pt}{\isacharparenright}{\kern0pt}\ {\isacharparenleft}{\kern0pt}\isaconst{rga{\isachardot}{\kern0pt}cpSnd}\ \isabound{k}{\isacharparenright}{\kern0pt}{\isacharparenright}{\kern0pt}\ {\isasymlongrightarrow}\ \isavar{ent}\ \isabound{{\isasymDelta}}\ {\isacharparenleft}{\kern0pt}\isaconst{rga{\isachardot}{\kern0pt}cmp}\ {\isacharparenleft}{\kern0pt}\isaconst{rga{\isachardot}{\kern0pt}validChkD}\ \isavar{Dt}{\isacharparenright}{\kern0pt}\ \isactrlbold {\isasymcdot}\ {\isacharparenleft}{\kern0pt}\isactrlbold S\ \isabound{k}{\isacharparenright}{\kern0pt}\ \isactrlbold {\isasymcdot}\ {\isacharparenleft}{\kern0pt}\isactrlbold S\ \isabound{k}{\isacharparenright}{\kern0pt}\ \isactrlbold {\isacharequal}{\kern0pt}\ \isactrlbold n\isaconst{Suc}\ {\isadigit{0}}{\isacharparenright}{\kern0pt}\ {\isasymlongrightarrow}\ \isavar{ent}\ \isabound{{\isasymDelta}}\ {\isacharparenleft}{\kern0pt}\isaconst{fo{\isacharunderscore}{\kern0pt}struct{\isachardot}{\kern0pt}cz{\isacharunderscore}{\kern0pt}NT}\ \isavar{sAll}\ {\isacharparenleft}{\kern0pt}{\isasymlambda}\isabound{x}\ \isabound{e}{\isachardot}{\kern0pt}\ \isavar{sPair}\ {\isacharparenleft}{\kern0pt}\isavar{sPair}\ \isabound{x}\ \isabound{x}{\isacharparenright}{\kern0pt}\ {\isacharparenleft}{\kern0pt}\isavar{sPair}\ \isabound{x}\ \isabound{e}{\isacharparenright}{\kern0pt}{\isacharparenright}{\kern0pt}\ {\isacharparenleft}{\kern0pt}\isaconst{kur{\isacharunderscore}{\kern0pt}fo{\isachardot}{\kern0pt}zsx{\isacharunderscore}{\kern0pt}At}\ \isavar{sEq}\ \isavar{sMem}\ \isavar{sAll}\ \isavar{sPair}\ \isavar{sUni}\ \isavar{sSep}\ \isavar{sEmp}\ \isavar{sRep}{\isacharparenright}{\kern0pt}\ \isactrlbold {\isasymcdot}\ \isaconst{rga{\isachardot}{\kern0pt}cpFst}\ \isabound{k}{\isacharparenright}{\kern0pt}}%
}%
\SNIP{Hybrids-Paper-Statements:thm:cz-arm-eqRefl+1-0}{%
\isakeywordONE{thm}\isamarkupfalse%
\ cz{\isacharunderscore}{\kern0pt}arm{\isacharunderscore}{\kern0pt}eqRefl%
\isanewline%
}%
\SNIP{Hybrids-Paper-Statements:thm:cz-arm-eqRefl+1-1}{%
\isa{\isaconst{kur{\isacharunderscore}{\kern0pt}fo{\isacharunderscore}{\kern0pt}nind}\ \isavar{sS}\ \isavar{sEq}\ \isavar{sMem}\ \isavar{sAll}\ \isavar{W}\ \isavar{HS}\ \isavar{ent}\ \isavar{sPair}\ \isavar{sUni}\ \isavar{sSep}\ \isavar{sEmp}\ \isavar{sRep}\ {\isasymLongrightarrow}\ {\isasymforall}\isabound{{\isasymDelta}}\ \isabound{k}{\isachardot}{\kern0pt}\ \isaconst{wfcW}\ \isavar{W}\ \isabound{{\isasymDelta}}\ {\isasymlongrightarrow}\ {\isacharparenleft}{\kern0pt}{\isasymforall}\isabound{{\isasymphi}}{\isachardot}{\kern0pt}\ \isavar{ent}\ \isavar{Gk}\ \isabound{{\isasymphi}}\ {\isasymlongrightarrow}\ \isavar{ent}\ \isabound{{\isasymDelta}}\ \isabound{{\isasymphi}}{\isacharparenright}{\kern0pt}\ {\isasymlongrightarrow}\ \isaconst{wft}\ \isabound{k}\ {\isasymlongrightarrow}\ \isavar{ent}\ \isabound{{\isasymDelta}}\ {\isacharparenleft}{\kern0pt}\isabound{k}\ \isactrlbold N{\isacharparenright}{\kern0pt}\ {\isasymlongrightarrow}\ \isavar{ent}\ \isabound{{\isasymDelta}}\ {\isacharparenleft}{\kern0pt}\isaconst{rga{\isachardot}{\kern0pt}cmp}\ \isaconst{rga{\isachardot}{\kern0pt}cz{\isacharunderscore}{\kern0pt}eqReflIdx}\ \isactrlbold {\isasymcdot}\ \isaconst{rga{\isachardot}{\kern0pt}cpPair}\ {\isacharparenleft}{\kern0pt}\isaconst{rga{\isachardot}{\kern0pt}cpSnd}\ \isabound{k}{\isacharparenright}{\kern0pt}\ {\isacharparenleft}{\kern0pt}\isaconst{rga{\isachardot}{\kern0pt}cpFst}\ {\isacharparenleft}{\kern0pt}\isaconst{rga{\isachardot}{\kern0pt}cpFst}\ \isabound{k}{\isacharparenright}{\kern0pt}{\isacharparenright}{\kern0pt}\ \isactrlbold {\isasymcdot}\ \isaconst{rga{\isachardot}{\kern0pt}cpSnd}\ {\isacharparenleft}{\kern0pt}\isaconst{rga{\isachardot}{\kern0pt}cpFst}\ \isabound{k}{\isacharparenright}{\kern0pt}\ \isactrlbold {\isasymnoteq}\ \isactrlbold {\isadigit{0}}{\isacharparenright}{\kern0pt}\ {\isasymlongrightarrow}\ \isavar{ent}\ \isabound{{\isasymDelta}}\ {\isacharparenleft}{\kern0pt}\isaconst{rga{\isachardot}{\kern0pt}ndAllT}\ {\isacharparenleft}{\kern0pt}\isaconst{fo{\isacharunderscore}{\kern0pt}struct{\isachardot}{\kern0pt}cz{\isacharunderscore}{\kern0pt}NT}\ \isavar{sAll}\ {\isacharparenleft}{\kern0pt}{\isasymlambda}\isabound{x}\ \isabound{e}{\isachardot}{\kern0pt}\ \isavar{sPair}\ {\isacharparenleft}{\kern0pt}\isavar{sPair}\ \isabound{x}\ \isabound{x}{\isacharparenright}{\kern0pt}\ {\isacharparenleft}{\kern0pt}\isavar{sPair}\ \isabound{x}\ \isabound{e}{\isacharparenright}{\kern0pt}{\isacharparenright}{\kern0pt}\ {\isacharparenleft}{\kern0pt}\isaconst{kur{\isacharunderscore}{\kern0pt}fo{\isachardot}{\kern0pt}zsx{\isacharunderscore}{\kern0pt}At}\ \isavar{sEq}\ \isavar{sMem}\ \isavar{sAll}\ \isavar{sPair}\ \isavar{sUni}\ \isavar{sSep}\ \isavar{sEmp}\ \isavar{sRep}{\isacharparenright}{\kern0pt}{\isacharparenright}{\kern0pt}\ {\isacharparenleft}{\kern0pt}\isaconst{rga{\isachardot}{\kern0pt}cpSnd}\ \isabound{k}{\isacharparenright}{\kern0pt}{\isacharparenright}{\kern0pt}\ {\isasymlongrightarrow}\ \isavar{ent}\ \isabound{{\isasymDelta}}\ {\isacharparenleft}{\kern0pt}\isaconst{rga{\isachardot}{\kern0pt}cmp}\ {\isacharparenleft}{\kern0pt}\isaconst{rga{\isachardot}{\kern0pt}validChkD}\ \isavar{Dt}{\isacharparenright}{\kern0pt}\ \isactrlbold {\isasymcdot}\ {\isacharparenleft}{\kern0pt}\isactrlbold S\ \isabound{k}{\isacharparenright}{\kern0pt}\ \isactrlbold {\isasymcdot}\ {\isacharparenleft}{\kern0pt}\isactrlbold S\ \isabound{k}{\isacharparenright}{\kern0pt}\ \isactrlbold {\isacharequal}{\kern0pt}\ \isactrlbold n\isaconst{Suc}\ {\isadigit{0}}{\isacharparenright}{\kern0pt}\ {\isasymlongrightarrow}\ \isavar{ent}\ \isabound{{\isasymDelta}}\ {\isacharparenleft}{\kern0pt}\isaconst{fo{\isacharunderscore}{\kern0pt}struct{\isachardot}{\kern0pt}cz{\isacharunderscore}{\kern0pt}NT}\ \isavar{sAll}\ {\isacharparenleft}{\kern0pt}{\isasymlambda}\isabound{x}\ \isabound{e}{\isachardot}{\kern0pt}\ \isavar{sPair}\ {\isacharparenleft}{\kern0pt}\isavar{sPair}\ \isabound{x}\ \isabound{x}{\isacharparenright}{\kern0pt}\ {\isacharparenleft}{\kern0pt}\isavar{sPair}\ \isabound{x}\ \isabound{e}{\isacharparenright}{\kern0pt}{\isacharparenright}{\kern0pt}\ {\isacharparenleft}{\kern0pt}\isaconst{kur{\isacharunderscore}{\kern0pt}fo{\isachardot}{\kern0pt}zsx{\isacharunderscore}{\kern0pt}At}\ \isavar{sEq}\ \isavar{sMem}\ \isavar{sAll}\ \isavar{sPair}\ \isavar{sUni}\ \isavar{sSep}\ \isavar{sEmp}\ \isavar{sRep}{\isacharparenright}{\kern0pt}\ \isactrlbold {\isasymcdot}\ \isaconst{rga{\isachardot}{\kern0pt}cpFst}\ \isabound{k}{\isacharparenright}{\kern0pt}}%
}%
\SNIP{Hybrids-Paper-Statements:thm:cz-arm-eqSubs+1-0}{%
\isakeywordONE{thm}\isamarkupfalse%
\ cz{\isacharunderscore}{\kern0pt}arm{\isacharunderscore}{\kern0pt}eqSubs%
\isanewline%
}%
\SNIP{Hybrids-Paper-Statements:thm:cz-arm-eqSubs+1-1}{%
\isa{\isaconst{kur{\isacharunderscore}{\kern0pt}fo{\isacharunderscore}{\kern0pt}nind}\ \isavar{sS}\ \isavar{sEq}\ \isavar{sMem}\ \isavar{sAll}\ \isavar{W}\ \isavar{HS}\ \isavar{ent}\ \isavar{sPair}\ \isavar{sUni}\ \isavar{sSep}\ \isavar{sEmp}\ \isavar{sRep}\ {\isasymLongrightarrow}\ {\isasymforall}\isabound{{\isasymDelta}}\ \isabound{k}{\isachardot}{\kern0pt}\ \isaconst{wfcW}\ \isavar{W}\ \isabound{{\isasymDelta}}\ {\isasymlongrightarrow}\ {\isacharparenleft}{\kern0pt}{\isasymforall}\isabound{{\isasymphi}}{\isachardot}{\kern0pt}\ \isavar{ent}\ \isavar{Gk}\ \isabound{{\isasymphi}}\ {\isasymlongrightarrow}\ \isavar{ent}\ \isabound{{\isasymDelta}}\ \isabound{{\isasymphi}}{\isacharparenright}{\kern0pt}\ {\isasymlongrightarrow}\ \isaconst{wft}\ \isabound{k}\ {\isasymlongrightarrow}\ \isavar{ent}\ \isabound{{\isasymDelta}}\ {\isacharparenleft}{\kern0pt}\isabound{k}\ \isactrlbold N{\isacharparenright}{\kern0pt}\ {\isasymlongrightarrow}\ \isavar{ent}\ \isabound{{\isasymDelta}}\ {\isacharparenleft}{\kern0pt}\isaconst{rga{\isachardot}{\kern0pt}cmp}\ \isaconst{rga{\isachardot}{\kern0pt}cz{\isacharunderscore}{\kern0pt}eqSubsIdx}\ \isactrlbold {\isasymcdot}\ \isaconst{rga{\isachardot}{\kern0pt}cpPair}\ {\isacharparenleft}{\kern0pt}\isaconst{rga{\isachardot}{\kern0pt}cpSnd}\ \isabound{k}{\isacharparenright}{\kern0pt}\ {\isacharparenleft}{\kern0pt}\isaconst{rga{\isachardot}{\kern0pt}cpFst}\ {\isacharparenleft}{\kern0pt}\isaconst{rga{\isachardot}{\kern0pt}cpFst}\ \isabound{k}{\isacharparenright}{\kern0pt}{\isacharparenright}{\kern0pt}\ \isactrlbold {\isasymcdot}\ \isaconst{rga{\isachardot}{\kern0pt}cpSnd}\ {\isacharparenleft}{\kern0pt}\isaconst{rga{\isachardot}{\kern0pt}cpFst}\ \isabound{k}{\isacharparenright}{\kern0pt}\ \isactrlbold {\isasymnoteq}\ \isactrlbold {\isadigit{0}}{\isacharparenright}{\kern0pt}\ {\isasymlongrightarrow}\ \isavar{ent}\ \isabound{{\isasymDelta}}\ {\isacharparenleft}{\kern0pt}\isaconst{rga{\isachardot}{\kern0pt}ndAllT}\ {\isacharparenleft}{\kern0pt}\isaconst{fo{\isacharunderscore}{\kern0pt}struct{\isachardot}{\kern0pt}cz{\isacharunderscore}{\kern0pt}NT}\ \isavar{sAll}\ {\isacharparenleft}{\kern0pt}{\isasymlambda}\isabound{x}\ \isabound{e}{\isachardot}{\kern0pt}\ \isavar{sPair}\ {\isacharparenleft}{\kern0pt}\isavar{sPair}\ \isabound{x}\ \isabound{x}{\isacharparenright}{\kern0pt}\ {\isacharparenleft}{\kern0pt}\isavar{sPair}\ \isabound{x}\ \isabound{e}{\isacharparenright}{\kern0pt}{\isacharparenright}{\kern0pt}\ {\isacharparenleft}{\kern0pt}\isaconst{kur{\isacharunderscore}{\kern0pt}fo{\isachardot}{\kern0pt}zsx{\isacharunderscore}{\kern0pt}At}\ \isavar{sEq}\ \isavar{sMem}\ \isavar{sAll}\ \isavar{sPair}\ \isavar{sUni}\ \isavar{sSep}\ \isavar{sEmp}\ \isavar{sRep}{\isacharparenright}{\kern0pt}{\isacharparenright}{\kern0pt}\ {\isacharparenleft}{\kern0pt}\isaconst{rga{\isachardot}{\kern0pt}cpSnd}\ \isabound{k}{\isacharparenright}{\kern0pt}{\isacharparenright}{\kern0pt}\ {\isasymlongrightarrow}\ \isavar{ent}\ \isabound{{\isasymDelta}}\ {\isacharparenleft}{\kern0pt}\isaconst{rga{\isachardot}{\kern0pt}cmp}\ {\isacharparenleft}{\kern0pt}\isaconst{rga{\isachardot}{\kern0pt}validChkD}\ \isavar{Dt}{\isacharparenright}{\kern0pt}\ \isactrlbold {\isasymcdot}\ {\isacharparenleft}{\kern0pt}\isactrlbold S\ \isabound{k}{\isacharparenright}{\kern0pt}\ \isactrlbold {\isasymcdot}\ {\isacharparenleft}{\kern0pt}\isactrlbold S\ \isabound{k}{\isacharparenright}{\kern0pt}\ \isactrlbold {\isacharequal}{\kern0pt}\ \isactrlbold n\isaconst{Suc}\ {\isadigit{0}}{\isacharparenright}{\kern0pt}\ {\isasymlongrightarrow}\ \isavar{ent}\ \isabound{{\isasymDelta}}\ {\isacharparenleft}{\kern0pt}\isaconst{fo{\isacharunderscore}{\kern0pt}struct{\isachardot}{\kern0pt}cz{\isacharunderscore}{\kern0pt}NT}\ \isavar{sAll}\ {\isacharparenleft}{\kern0pt}{\isasymlambda}\isabound{x}\ \isabound{e}{\isachardot}{\kern0pt}\ \isavar{sPair}\ {\isacharparenleft}{\kern0pt}\isavar{sPair}\ \isabound{x}\ \isabound{x}{\isacharparenright}{\kern0pt}\ {\isacharparenleft}{\kern0pt}\isavar{sPair}\ \isabound{x}\ \isabound{e}{\isacharparenright}{\kern0pt}{\isacharparenright}{\kern0pt}\ {\isacharparenleft}{\kern0pt}\isaconst{kur{\isacharunderscore}{\kern0pt}fo{\isachardot}{\kern0pt}zsx{\isacharunderscore}{\kern0pt}At}\ \isavar{sEq}\ \isavar{sMem}\ \isavar{sAll}\ \isavar{sPair}\ \isavar{sUni}\ \isavar{sSep}\ \isavar{sEmp}\ \isavar{sRep}{\isacharparenright}{\kern0pt}\ \isactrlbold {\isasymcdot}\ \isaconst{rga{\isachardot}{\kern0pt}cpFst}\ \isabound{k}{\isacharparenright}{\kern0pt}}%
}%
\SNIP{Hybrids-Paper-Statements:thm:cz-arm-eqSym+1-0}{%
\isakeywordONE{thm}\isamarkupfalse%
\ cz{\isacharunderscore}{\kern0pt}arm{\isacharunderscore}{\kern0pt}eqSym%
\isanewline%
}%
\SNIP{Hybrids-Paper-Statements:thm:cz-arm-eqSym+1-1}{%
\isa{\isaconst{kur{\isacharunderscore}{\kern0pt}fo{\isacharunderscore}{\kern0pt}nind}\ \isavar{sS}\ \isavar{sEq}\ \isavar{sMem}\ \isavar{sAll}\ \isavar{W}\ \isavar{HS}\ \isavar{ent}\ \isavar{sPair}\ \isavar{sUni}\ \isavar{sSep}\ \isavar{sEmp}\ \isavar{sRep}\ {\isasymLongrightarrow}\ {\isasymforall}\isabound{{\isasymDelta}}\ \isabound{k}{\isachardot}{\kern0pt}\ \isaconst{wfcW}\ \isavar{W}\ \isabound{{\isasymDelta}}\ {\isasymlongrightarrow}\ {\isacharparenleft}{\kern0pt}{\isasymforall}\isabound{{\isasymphi}}{\isachardot}{\kern0pt}\ \isavar{ent}\ \isavar{Gk}\ \isabound{{\isasymphi}}\ {\isasymlongrightarrow}\ \isavar{ent}\ \isabound{{\isasymDelta}}\ \isabound{{\isasymphi}}{\isacharparenright}{\kern0pt}\ {\isasymlongrightarrow}\ \isaconst{wft}\ \isabound{k}\ {\isasymlongrightarrow}\ \isavar{ent}\ \isabound{{\isasymDelta}}\ {\isacharparenleft}{\kern0pt}\isabound{k}\ \isactrlbold N{\isacharparenright}{\kern0pt}\ {\isasymlongrightarrow}\ \isavar{ent}\ \isabound{{\isasymDelta}}\ {\isacharparenleft}{\kern0pt}\isaconst{rga{\isachardot}{\kern0pt}cmp}\ \isaconst{rga{\isachardot}{\kern0pt}cz{\isacharunderscore}{\kern0pt}eqSymIdx}\ \isactrlbold {\isasymcdot}\ \isaconst{rga{\isachardot}{\kern0pt}cpPair}\ {\isacharparenleft}{\kern0pt}\isaconst{rga{\isachardot}{\kern0pt}cpSnd}\ \isabound{k}{\isacharparenright}{\kern0pt}\ {\isacharparenleft}{\kern0pt}\isaconst{rga{\isachardot}{\kern0pt}cpFst}\ {\isacharparenleft}{\kern0pt}\isaconst{rga{\isachardot}{\kern0pt}cpFst}\ \isabound{k}{\isacharparenright}{\kern0pt}{\isacharparenright}{\kern0pt}\ \isactrlbold {\isasymcdot}\ \isaconst{rga{\isachardot}{\kern0pt}cpSnd}\ {\isacharparenleft}{\kern0pt}\isaconst{rga{\isachardot}{\kern0pt}cpFst}\ \isabound{k}{\isacharparenright}{\kern0pt}\ \isactrlbold {\isasymnoteq}\ \isactrlbold {\isadigit{0}}{\isacharparenright}{\kern0pt}\ {\isasymlongrightarrow}\ \isavar{ent}\ \isabound{{\isasymDelta}}\ {\isacharparenleft}{\kern0pt}\isaconst{rga{\isachardot}{\kern0pt}ndAllT}\ {\isacharparenleft}{\kern0pt}\isaconst{fo{\isacharunderscore}{\kern0pt}struct{\isachardot}{\kern0pt}cz{\isacharunderscore}{\kern0pt}NT}\ \isavar{sAll}\ {\isacharparenleft}{\kern0pt}{\isasymlambda}\isabound{x}\ \isabound{e}{\isachardot}{\kern0pt}\ \isavar{sPair}\ {\isacharparenleft}{\kern0pt}\isavar{sPair}\ \isabound{x}\ \isabound{x}{\isacharparenright}{\kern0pt}\ {\isacharparenleft}{\kern0pt}\isavar{sPair}\ \isabound{x}\ \isabound{e}{\isacharparenright}{\kern0pt}{\isacharparenright}{\kern0pt}\ {\isacharparenleft}{\kern0pt}\isaconst{kur{\isacharunderscore}{\kern0pt}fo{\isachardot}{\kern0pt}zsx{\isacharunderscore}{\kern0pt}At}\ \isavar{sEq}\ \isavar{sMem}\ \isavar{sAll}\ \isavar{sPair}\ \isavar{sUni}\ \isavar{sSep}\ \isavar{sEmp}\ \isavar{sRep}{\isacharparenright}{\kern0pt}{\isacharparenright}{\kern0pt}\ {\isacharparenleft}{\kern0pt}\isaconst{rga{\isachardot}{\kern0pt}cpSnd}\ \isabound{k}{\isacharparenright}{\kern0pt}{\isacharparenright}{\kern0pt}\ {\isasymlongrightarrow}\ \isavar{ent}\ \isabound{{\isasymDelta}}\ {\isacharparenleft}{\kern0pt}\isaconst{rga{\isachardot}{\kern0pt}cmp}\ {\isacharparenleft}{\kern0pt}\isaconst{rga{\isachardot}{\kern0pt}validChkD}\ \isavar{Dt}{\isacharparenright}{\kern0pt}\ \isactrlbold {\isasymcdot}\ {\isacharparenleft}{\kern0pt}\isactrlbold S\ \isabound{k}{\isacharparenright}{\kern0pt}\ \isactrlbold {\isasymcdot}\ {\isacharparenleft}{\kern0pt}\isactrlbold S\ \isabound{k}{\isacharparenright}{\kern0pt}\ \isactrlbold {\isacharequal}{\kern0pt}\ \isactrlbold n\isaconst{Suc}\ {\isadigit{0}}{\isacharparenright}{\kern0pt}\ {\isasymlongrightarrow}\ \isavar{ent}\ \isabound{{\isasymDelta}}\ {\isacharparenleft}{\kern0pt}\isaconst{fo{\isacharunderscore}{\kern0pt}struct{\isachardot}{\kern0pt}cz{\isacharunderscore}{\kern0pt}NT}\ \isavar{sAll}\ {\isacharparenleft}{\kern0pt}{\isasymlambda}\isabound{x}\ \isabound{e}{\isachardot}{\kern0pt}\ \isavar{sPair}\ {\isacharparenleft}{\kern0pt}\isavar{sPair}\ \isabound{x}\ \isabound{x}{\isacharparenright}{\kern0pt}\ {\isacharparenleft}{\kern0pt}\isavar{sPair}\ \isabound{x}\ \isabound{e}{\isacharparenright}{\kern0pt}{\isacharparenright}{\kern0pt}\ {\isacharparenleft}{\kern0pt}\isaconst{kur{\isacharunderscore}{\kern0pt}fo{\isachardot}{\kern0pt}zsx{\isacharunderscore}{\kern0pt}At}\ \isavar{sEq}\ \isavar{sMem}\ \isavar{sAll}\ \isavar{sPair}\ \isavar{sUni}\ \isavar{sSep}\ \isavar{sEmp}\ \isavar{sRep}{\isacharparenright}{\kern0pt}\ \isactrlbold {\isasymcdot}\ \isaconst{rga{\isachardot}{\kern0pt}cpFst}\ \isabound{k}{\isacharparenright}{\kern0pt}}%
}%
\SNIP{Hybrids-Paper-Statements:thm:cz-arm-eqTrans+1-0}{%
\isakeywordONE{thm}\isamarkupfalse%
\ cz{\isacharunderscore}{\kern0pt}arm{\isacharunderscore}{\kern0pt}eqTrans%
\isanewline%
}%
\SNIP{Hybrids-Paper-Statements:thm:cz-arm-eqTrans+1-1}{%
\isa{\isaconst{kur{\isacharunderscore}{\kern0pt}fo{\isacharunderscore}{\kern0pt}nind}\ \isavar{sS}\ \isavar{sEq}\ \isavar{sMem}\ \isavar{sAll}\ \isavar{W}\ \isavar{HS}\ \isavar{ent}\ \isavar{sPair}\ \isavar{sUni}\ \isavar{sSep}\ \isavar{sEmp}\ \isavar{sRep}\ {\isasymLongrightarrow}\ {\isasymforall}\isabound{{\isasymDelta}}\ \isabound{k}{\isachardot}{\kern0pt}\ \isaconst{wfcW}\ \isavar{W}\ \isabound{{\isasymDelta}}\ {\isasymlongrightarrow}\ {\isacharparenleft}{\kern0pt}{\isasymforall}\isabound{{\isasymphi}}{\isachardot}{\kern0pt}\ \isavar{ent}\ \isavar{Gk}\ \isabound{{\isasymphi}}\ {\isasymlongrightarrow}\ \isavar{ent}\ \isabound{{\isasymDelta}}\ \isabound{{\isasymphi}}{\isacharparenright}{\kern0pt}\ {\isasymlongrightarrow}\ \isaconst{wft}\ \isabound{k}\ {\isasymlongrightarrow}\ \isavar{ent}\ \isabound{{\isasymDelta}}\ {\isacharparenleft}{\kern0pt}\isabound{k}\ \isactrlbold N{\isacharparenright}{\kern0pt}\ {\isasymlongrightarrow}\ \isavar{ent}\ \isabound{{\isasymDelta}}\ {\isacharparenleft}{\kern0pt}\isaconst{rga{\isachardot}{\kern0pt}cmp}\ \isaconst{rga{\isachardot}{\kern0pt}cz{\isacharunderscore}{\kern0pt}eqTransIdx}\ \isactrlbold {\isasymcdot}\ \isaconst{rga{\isachardot}{\kern0pt}cpPair}\ {\isacharparenleft}{\kern0pt}\isaconst{rga{\isachardot}{\kern0pt}cpSnd}\ \isabound{k}{\isacharparenright}{\kern0pt}\ {\isacharparenleft}{\kern0pt}\isaconst{rga{\isachardot}{\kern0pt}cpFst}\ {\isacharparenleft}{\kern0pt}\isaconst{rga{\isachardot}{\kern0pt}cpFst}\ \isabound{k}{\isacharparenright}{\kern0pt}{\isacharparenright}{\kern0pt}\ \isactrlbold {\isasymcdot}\ \isaconst{rga{\isachardot}{\kern0pt}cpSnd}\ {\isacharparenleft}{\kern0pt}\isaconst{rga{\isachardot}{\kern0pt}cpFst}\ \isabound{k}{\isacharparenright}{\kern0pt}\ \isactrlbold {\isasymnoteq}\ \isactrlbold {\isadigit{0}}{\isacharparenright}{\kern0pt}\ {\isasymlongrightarrow}\ \isavar{ent}\ \isabound{{\isasymDelta}}\ {\isacharparenleft}{\kern0pt}\isaconst{rga{\isachardot}{\kern0pt}ndAllT}\ {\isacharparenleft}{\kern0pt}\isaconst{fo{\isacharunderscore}{\kern0pt}struct{\isachardot}{\kern0pt}cz{\isacharunderscore}{\kern0pt}NT}\ \isavar{sAll}\ {\isacharparenleft}{\kern0pt}{\isasymlambda}\isabound{x}\ \isabound{e}{\isachardot}{\kern0pt}\ \isavar{sPair}\ {\isacharparenleft}{\kern0pt}\isavar{sPair}\ \isabound{x}\ \isabound{x}{\isacharparenright}{\kern0pt}\ {\isacharparenleft}{\kern0pt}\isavar{sPair}\ \isabound{x}\ \isabound{e}{\isacharparenright}{\kern0pt}{\isacharparenright}{\kern0pt}\ {\isacharparenleft}{\kern0pt}\isaconst{kur{\isacharunderscore}{\kern0pt}fo{\isachardot}{\kern0pt}zsx{\isacharunderscore}{\kern0pt}At}\ \isavar{sEq}\ \isavar{sMem}\ \isavar{sAll}\ \isavar{sPair}\ \isavar{sUni}\ \isavar{sSep}\ \isavar{sEmp}\ \isavar{sRep}{\isacharparenright}{\kern0pt}{\isacharparenright}{\kern0pt}\ {\isacharparenleft}{\kern0pt}\isaconst{rga{\isachardot}{\kern0pt}cpSnd}\ \isabound{k}{\isacharparenright}{\kern0pt}{\isacharparenright}{\kern0pt}\ {\isasymlongrightarrow}\ \isavar{ent}\ \isabound{{\isasymDelta}}\ {\isacharparenleft}{\kern0pt}\isaconst{rga{\isachardot}{\kern0pt}cmp}\ {\isacharparenleft}{\kern0pt}\isaconst{rga{\isachardot}{\kern0pt}validChkD}\ \isavar{Dt}{\isacharparenright}{\kern0pt}\ \isactrlbold {\isasymcdot}\ {\isacharparenleft}{\kern0pt}\isactrlbold S\ \isabound{k}{\isacharparenright}{\kern0pt}\ \isactrlbold {\isasymcdot}\ {\isacharparenleft}{\kern0pt}\isactrlbold S\ \isabound{k}{\isacharparenright}{\kern0pt}\ \isactrlbold {\isacharequal}{\kern0pt}\ \isactrlbold n\isaconst{Suc}\ {\isadigit{0}}{\isacharparenright}{\kern0pt}\ {\isasymlongrightarrow}\ \isavar{ent}\ \isabound{{\isasymDelta}}\ {\isacharparenleft}{\kern0pt}\isaconst{fo{\isacharunderscore}{\kern0pt}struct{\isachardot}{\kern0pt}cz{\isacharunderscore}{\kern0pt}NT}\ \isavar{sAll}\ {\isacharparenleft}{\kern0pt}{\isasymlambda}\isabound{x}\ \isabound{e}{\isachardot}{\kern0pt}\ \isavar{sPair}\ {\isacharparenleft}{\kern0pt}\isavar{sPair}\ \isabound{x}\ \isabound{x}{\isacharparenright}{\kern0pt}\ {\isacharparenleft}{\kern0pt}\isavar{sPair}\ \isabound{x}\ \isabound{e}{\isacharparenright}{\kern0pt}{\isacharparenright}{\kern0pt}\ {\isacharparenleft}{\kern0pt}\isaconst{kur{\isacharunderscore}{\kern0pt}fo{\isachardot}{\kern0pt}zsx{\isacharunderscore}{\kern0pt}At}\ \isavar{sEq}\ \isavar{sMem}\ \isavar{sAll}\ \isavar{sPair}\ \isavar{sUni}\ \isavar{sSep}\ \isavar{sEmp}\ \isavar{sRep}{\isacharparenright}{\kern0pt}\ \isactrlbold {\isasymcdot}\ \isaconst{rga{\isachardot}{\kern0pt}cpFst}\ \isabound{k}{\isacharparenright}{\kern0pt}}%
}%
\SNIP{Hybrids-Paper-Statements:thm:cz-rootE+1-0}{%
\isakeywordONE{thm}\isamarkupfalse%
\ cz{\isacharunderscore}{\kern0pt}rootE%
\isanewline%
}%
\SNIP{Hybrids-Paper-Statements:thm:cz-rootE+1-1}{%
\isa{{\isasymlbrakk}\isaconst{kur{\isacharunderscore}{\kern0pt}fo{\isacharunderscore}{\kern0pt}nind}\ \isavar{sS}\ \isavar{sEq}\ \isavar{sMem}\ \isavar{sAll}\ \isavar{W}\ \isavar{HS}\ \isavar{ent}\ \isavar{sPair}\ \isavar{sUni}\ \isavar{sSep}\ \isavar{sEmp}\ \isavar{sRep}{\isacharsemicolon}{\kern0pt}\ \isaconst{wfcW}\ \isavar{W}\ \isavar{{\isasymTheta}}{\isacharsemicolon}{\kern0pt}\ \isaconst{wft}\ \isavar{j}{\isacharsemicolon}{\kern0pt}\ \isavar{ent}\ \isavar{{\isasymTheta}}\ {\isacharparenleft}{\kern0pt}\isavar{j}\ \isactrlbold N{\isacharparenright}{\kern0pt}{\isacharsemicolon}{\kern0pt}\ \isavar{ent}\ \isavar{{\isasymTheta}}\ {\isacharparenleft}{\kern0pt}\isaconst{rga{\isachardot}{\kern0pt}cmp}\ \isaconst{rga{\isachardot}{\kern0pt}length{\isacharunderscore}{\kern0pt}encIdx}\ \isactrlbold {\isasymcdot}\ \isaconst{rga{\isachardot}{\kern0pt}cpFst}\ \isavar{j}\ \isactrlbold {\isasymcdot}\ \isaconst{rga{\isachardot}{\kern0pt}cpFst}\ \isavar{j}\ \isactrlbold {\isacharequal}{\kern0pt}\ \isactrlbold {\isadigit{0}}{\isacharparenright}{\kern0pt}{\isacharsemicolon}{\kern0pt}\ \isavar{ent}\ \isavar{{\isasymTheta}}\ {\isacharparenleft}{\kern0pt}\isaconst{rga{\isachardot}{\kern0pt}cpSnd}\ \isavar{j}\ \isactrlbold {\isacharequal}{\kern0pt}\ \isaconst{rga{\isachardot}{\kern0pt}cz{\isacharunderscore}{\kern0pt}badE}{\isacharparenright}{\kern0pt}{\isacharsemicolon}{\kern0pt}\ \isavar{ent}\ \isavar{{\isasymTheta}}\ {\isacharparenleft}{\kern0pt}\isaconst{fo{\isacharunderscore}{\kern0pt}struct{\isachardot}{\kern0pt}cz{\isacharunderscore}{\kern0pt}NT}\ \isavar{sAll}\ {\isacharparenleft}{\kern0pt}{\isasymlambda}\isabound{x}\ \isabound{e}{\isachardot}{\kern0pt}\ \isavar{sPair}\ {\isacharparenleft}{\kern0pt}\isavar{sPair}\ \isabound{x}\ \isabound{x}{\isacharparenright}{\kern0pt}\ {\isacharparenleft}{\kern0pt}\isavar{sPair}\ \isabound{x}\ \isabound{e}{\isacharparenright}{\kern0pt}{\isacharparenright}{\kern0pt}\ {\isacharparenleft}{\kern0pt}\isaconst{kur{\isacharunderscore}{\kern0pt}fo{\isachardot}{\kern0pt}zsx{\isacharunderscore}{\kern0pt}At}\ \isavar{sEq}\ \isavar{sMem}\ \isavar{sAll}\ \isavar{sPair}\ \isavar{sUni}\ \isavar{sSep}\ \isavar{sEmp}\ \isavar{sRep}{\isacharparenright}{\kern0pt}\ \isactrlbold {\isasymcdot}\ \isavar{j}{\isacharparenright}{\kern0pt}{\isasymrbrakk}\ {\isasymLongrightarrow}\ \isavar{ent}\ \isavar{{\isasymTheta}}\ {\isacharparenleft}{\kern0pt}\isactrlbold S\ \isactrlbold {\isadigit{0}}\ \isactrlbold {\isacharequal}{\kern0pt}\ \isactrlbold {\isadigit{0}}{\isacharparenright}{\kern0pt}}%
}%
\SNIP{Hybrids-Paper-Statements:thm:cz-sep-Sat+1-0}{%
\isakeywordONE{thm}\isamarkupfalse%
\ cz{\isacharunderscore}{\kern0pt}sep{\isacharunderscore}{\kern0pt}Sat%
\isanewline%
}%
\SNIP{Hybrids-Paper-Statements:thm:cz-sep-Sat+1-1}{%
\isa{{\isasymlbrakk}\isaconst{kur{\isacharunderscore}{\kern0pt}fo{\isacharunderscore}{\kern0pt}nind}\ \isavar{sS}\ \isavar{sEq}\ \isavar{sMem}\ \isavar{sAll}\ \isavar{W}\ \isavar{HS}\ \isavar{ent}\ \isavar{sPair}\ \isavar{sUni}\ \isavar{sSep}\ \isavar{sEmp}\ \isavar{sRep}{\isacharsemicolon}{\kern0pt}\ \isaconst{wfcW}\ \isavar{W}\ \isavar{{\isasymGamma}}{\isacharsemicolon}{\kern0pt}\ \isavar{ent}\ \isavar{{\isasymGamma}}\ {\isacharparenleft}{\kern0pt}\isavar{h}\ \isactrlbold N{\isacharparenright}{\kern0pt}{\isacharsemicolon}{\kern0pt}\ \isaconst{wft}\ \isavar{h}{\isacharsemicolon}{\kern0pt}\ \isavar{ent}\ \isavar{{\isasymGamma}}\ {\isacharparenleft}{\kern0pt}\isavar{sS}\ \isavar{e}{\isacharparenright}{\kern0pt}{\isacharsemicolon}{\kern0pt}\ \isavar{ent}\ \isavar{{\isasymGamma}}\ {\isacharparenleft}{\kern0pt}\isavar{H{\isadigit{0}}{\isachardot}{\kern0pt}{\isadigit{0}}}\ \isactrlbold N{\isacharparenright}{\kern0pt}{\isacharsemicolon}{\kern0pt}\ \isaconst{wft}\ \isavar{H{\isadigit{0}}{\isachardot}{\kern0pt}{\isadigit{0}}}{\isacharsemicolon}{\kern0pt}\ \isavar{ent}\ \isavar{{\isasymGamma}}\ {\isacharparenleft}{\kern0pt}\isavar{H{\isadigit{0}}{\isachardot}{\kern0pt}{\isadigit{0}}}\ \isactrlbold {\isacharequal}{\kern0pt}\ \isaconst{rga{\isachardot}{\kern0pt}zrn{\isacharunderscore}{\kern0pt}iRen}\ {\isacharparenleft}{\kern0pt}\isaconst{rga{\isachardot}{\kern0pt}zrn{\isacharunderscore}{\kern0pt}mk}\ {\isacharparenleft}{\kern0pt}\isactrlbold n{\isadigit{1}}{\isacharparenright}{\kern0pt}\ \isactrlbold {\isadigit{0}}\ {\isacharparenleft}{\kern0pt}\isactrlbold n{\isadigit{0}}{\isacharparenright}{\kern0pt}\ {\isacharparenleft}{\kern0pt}\isactrlbold n{\isadigit{3}}{\isacharparenright}{\kern0pt}{\isacharparenright}{\kern0pt}\ \isavar{h}{\isacharparenright}{\kern0pt}{\isasymrbrakk}\ {\isasymLongrightarrow}\ \isavar{ent}\ \isavar{{\isasymGamma}}\ {\isacharparenleft}{\kern0pt}\isaconst{fo{\isacharunderscore}{\kern0pt}struct{\isachardot}{\kern0pt}zsx{\isacharunderscore}{\kern0pt}Sat}\ \isavar{sAll}\ {\isacharparenleft}{\kern0pt}{\isasymlambda}\isabound{x}\ \isabound{e}{\isachardot}{\kern0pt}\ \isavar{sPair}\ {\isacharparenleft}{\kern0pt}\isavar{sPair}\ \isabound{x}\ \isabound{x}{\isacharparenright}{\kern0pt}\ {\isacharparenleft}{\kern0pt}\isavar{sPair}\ \isabound{x}\ \isabound{e}{\isacharparenright}{\kern0pt}{\isacharparenright}{\kern0pt}\ {\isacharparenleft}{\kern0pt}\isaconst{kur{\isacharunderscore}{\kern0pt}fo{\isachardot}{\kern0pt}zsx{\isacharunderscore}{\kern0pt}At}\ \isavar{sEq}\ \isavar{sMem}\ \isavar{sAll}\ \isavar{sPair}\ \isavar{sUni}\ \isavar{sSep}\ \isavar{sEmp}\ \isavar{sRep}{\isacharparenright}{\kern0pt}\ {\isacharparenleft}{\kern0pt}\isaconst{rga{\isachardot}{\kern0pt}cz{\isacharunderscore}{\kern0pt}tcode}\ \isaconst{cz{\isacharunderscore}{\kern0pt}sepT}\ {\isacharparenleft}{\kern0pt}{\isasymlambda}{\isacharunderscore}{\kern0pt}{\isachardot}{\kern0pt}\ \isavar{H{\isadigit{0}}{\isachardot}{\kern0pt}{\isadigit{0}}}{\isacharparenright}{\kern0pt}{\isacharparenright}{\kern0pt}\ \isavar{e}{\isacharparenright}{\kern0pt}}%
}%
\SNIP{Hybrids-Paper-Statements:thm:cz-tbl17-arms+1-0}{%
\isakeywordONE{thm}\isamarkupfalse%
\ cz{\isacharunderscore}{\kern0pt}tbl{\isadigit{1}}{\isadigit{7}}{\isacharunderscore}{\kern0pt}arms%
\isanewline%
}%
\SNIP{Hybrids-Paper-Statements:thm:cz-tbl17-arms+1-1}{%
\isa{{\isasymlbrakk}\isaconst{kur{\isacharunderscore}{\kern0pt}fo{\isacharunderscore}{\kern0pt}nind}\ \isavar{sS}\ \isavar{sEq}\ \isavar{sMem}\ \isavar{sAll}\ \isavar{W}\ \isavar{HS}\ \isavar{ent}\ \isavar{sPair}\ \isavar{sUni}\ \isavar{sSep}\ \isavar{sEmp}\ \isavar{sRep}{\isacharsemicolon}{\kern0pt}\ \isavar{E}\ {\isasymin}\ \isaconst{set}\ \isaconst{rga{\isachardot}{\kern0pt}cz{\isacharunderscore}{\kern0pt}tbl{\isadigit{1}}{\isadigit{7}}}{\isasymrbrakk}\ {\isasymLongrightarrow}\ {\isasymforall}\isabound{{\isasymDelta}}\ \isabound{k}{\isachardot}{\kern0pt}\ \isaconst{wfcW}\ \isavar{W}\ \isabound{{\isasymDelta}}\ {\isasymlongrightarrow}\ {\isacharparenleft}{\kern0pt}{\isasymforall}\isabound{{\isasymphi}}{\isachardot}{\kern0pt}\ \isavar{ent}\ \isavar{Gk}\ \isabound{{\isasymphi}}\ {\isasymlongrightarrow}\ \isavar{ent}\ \isabound{{\isasymDelta}}\ \isabound{{\isasymphi}}{\isacharparenright}{\kern0pt}\ {\isasymlongrightarrow}\ \isaconst{wft}\ \isabound{k}\ {\isasymlongrightarrow}\ \isavar{ent}\ \isabound{{\isasymDelta}}\ {\isacharparenleft}{\kern0pt}\isabound{k}\ \isactrlbold N{\isacharparenright}{\kern0pt}\ {\isasymlongrightarrow}\ \isavar{ent}\ \isabound{{\isasymDelta}}\ {\isacharparenleft}{\kern0pt}\isaconst{rga{\isachardot}{\kern0pt}cmp}\ \isavar{E}\ \isactrlbold {\isasymcdot}\ \isaconst{rga{\isachardot}{\kern0pt}cpPair}\ {\isacharparenleft}{\kern0pt}\isaconst{rga{\isachardot}{\kern0pt}cpSnd}\ \isabound{k}{\isacharparenright}{\kern0pt}\ {\isacharparenleft}{\kern0pt}\isaconst{rga{\isachardot}{\kern0pt}cpFst}\ {\isacharparenleft}{\kern0pt}\isaconst{rga{\isachardot}{\kern0pt}cpFst}\ \isabound{k}{\isacharparenright}{\kern0pt}{\isacharparenright}{\kern0pt}\ \isactrlbold {\isasymcdot}\ \isaconst{rga{\isachardot}{\kern0pt}cpSnd}\ {\isacharparenleft}{\kern0pt}\isaconst{rga{\isachardot}{\kern0pt}cpFst}\ \isabound{k}{\isacharparenright}{\kern0pt}\ \isactrlbold {\isasymnoteq}\ \isactrlbold {\isadigit{0}}{\isacharparenright}{\kern0pt}\ {\isasymlongrightarrow}\ \isavar{ent}\ \isabound{{\isasymDelta}}\ {\isacharparenleft}{\kern0pt}\isaconst{rga{\isachardot}{\kern0pt}ndAllT}\ {\isacharparenleft}{\kern0pt}\isaconst{fo{\isacharunderscore}{\kern0pt}struct{\isachardot}{\kern0pt}cz{\isacharunderscore}{\kern0pt}NT}\ \isavar{sAll}\ {\isacharparenleft}{\kern0pt}{\isasymlambda}\isabound{x}\ \isabound{e}{\isachardot}{\kern0pt}\ \isavar{sPair}\ {\isacharparenleft}{\kern0pt}\isavar{sPair}\ \isabound{x}\ \isabound{x}{\isacharparenright}{\kern0pt}\ {\isacharparenleft}{\kern0pt}\isavar{sPair}\ \isabound{x}\ \isabound{e}{\isacharparenright}{\kern0pt}{\isacharparenright}{\kern0pt}\ {\isacharparenleft}{\kern0pt}\isaconst{kur{\isacharunderscore}{\kern0pt}fo{\isachardot}{\kern0pt}zsx{\isacharunderscore}{\kern0pt}At}\ \isavar{sEq}\ \isavar{sMem}\ \isavar{sAll}\ \isavar{sPair}\ \isavar{sUni}\ \isavar{sSep}\ \isavar{sEmp}\ \isavar{sRep}{\isacharparenright}{\kern0pt}{\isacharparenright}{\kern0pt}\ {\isacharparenleft}{\kern0pt}\isaconst{rga{\isachardot}{\kern0pt}cpSnd}\ \isabound{k}{\isacharparenright}{\kern0pt}{\isacharparenright}{\kern0pt}\ {\isasymlongrightarrow}\ \isavar{ent}\ \isabound{{\isasymDelta}}\ {\isacharparenleft}{\kern0pt}\isaconst{rga{\isachardot}{\kern0pt}cmp}\ {\isacharparenleft}{\kern0pt}\isaconst{rga{\isachardot}{\kern0pt}validChkD}\ \isavar{Dt}{\isacharparenright}{\kern0pt}\ \isactrlbold {\isasymcdot}\ {\isacharparenleft}{\kern0pt}\isactrlbold S\ \isabound{k}{\isacharparenright}{\kern0pt}\ \isactrlbold {\isasymcdot}\ {\isacharparenleft}{\kern0pt}\isactrlbold S\ \isabound{k}{\isacharparenright}{\kern0pt}\ \isactrlbold {\isacharequal}{\kern0pt}\ \isactrlbold n\isaconst{Suc}\ {\isadigit{0}}{\isacharparenright}{\kern0pt}\ {\isasymlongrightarrow}\ \isavar{ent}\ \isabound{{\isasymDelta}}\ {\isacharparenleft}{\kern0pt}\isaconst{fo{\isacharunderscore}{\kern0pt}struct{\isachardot}{\kern0pt}cz{\isacharunderscore}{\kern0pt}NT}\ \isavar{sAll}\ {\isacharparenleft}{\kern0pt}{\isasymlambda}\isabound{x}\ \isabound{e}{\isachardot}{\kern0pt}\ \isavar{sPair}\ {\isacharparenleft}{\kern0pt}\isavar{sPair}\ \isabound{x}\ \isabound{x}{\isacharparenright}{\kern0pt}\ {\isacharparenleft}{\kern0pt}\isavar{sPair}\ \isabound{x}\ \isabound{e}{\isacharparenright}{\kern0pt}{\isacharparenright}{\kern0pt}\ {\isacharparenleft}{\kern0pt}\isaconst{kur{\isacharunderscore}{\kern0pt}fo{\isachardot}{\kern0pt}zsx{\isacharunderscore}{\kern0pt}At}\ \isavar{sEq}\ \isavar{sMem}\ \isavar{sAll}\ \isavar{sPair}\ \isavar{sUni}\ \isavar{sSep}\ \isavar{sEmp}\ \isavar{sRep}{\isacharparenright}{\kern0pt}\ \isactrlbold {\isasymcdot}\ \isaconst{rga{\isachardot}{\kern0pt}cpFst}\ \isabound{k}{\isacharparenright}{\kern0pt}}%
}%
\SNIP{Hybrids-Paper-Statements:thm:cz-tbl-ConE+1-0}{%
\isakeywordONE{thm}\isamarkupfalse%
\ cz{\isacharunderscore}{\kern0pt}tbl{\isacharunderscore}{\kern0pt}ConE%
\isanewline%
}%
\SNIP{Hybrids-Paper-Statements:thm:cz-tbl-ConE+1-1}{%
\isa{{\isasymlbrakk}\isaconst{kur{\isacharunderscore}{\kern0pt}fo{\isacharunderscore}{\kern0pt}nind}\ \isavar{sS}\ \isavar{sEq}\ \isavar{sMem}\ \isavar{sAll}\ \isavar{W}\ \isavar{HS}\ \isavar{ent}\ \isavar{sPair}\ \isavar{sUni}\ \isavar{sSep}\ \isavar{sEmp}\ \isavar{sRep}{\isacharsemicolon}{\kern0pt}\ {\isasymAnd}\isabound{E}{\isachardot}{\kern0pt}\ \isabound{E}\ {\isasymin}\ \isaconst{set}\ \isavar{Es}\ {\isasymLongrightarrow}\ {\isasymforall}\isabound{{\isasymDelta}}\ \isabound{k}{\isachardot}{\kern0pt}\ \isaconst{wfcW}\ \isavar{W}\ \isabound{{\isasymDelta}}\ {\isasymlongrightarrow}\ {\isacharparenleft}{\kern0pt}{\isasymforall}\isabound{{\isasymphi}}{\isachardot}{\kern0pt}\ \isavar{ent}\ {\isasymemptyset}\ \isabound{{\isasymphi}}\ {\isasymlongrightarrow}\ \isavar{ent}\ \isabound{{\isasymDelta}}\ \isabound{{\isasymphi}}{\isacharparenright}{\kern0pt}\ {\isasymlongrightarrow}\ \isaconst{wft}\ \isabound{k}\ {\isasymlongrightarrow}\ \isavar{ent}\ \isabound{{\isasymDelta}}\ {\isacharparenleft}{\kern0pt}\isabound{k}\ \isactrlbold N{\isacharparenright}{\kern0pt}\ {\isasymlongrightarrow}\ \isavar{ent}\ \isabound{{\isasymDelta}}\ {\isacharparenleft}{\kern0pt}\isaconst{rga{\isachardot}{\kern0pt}cmp}\ \isabound{E}\ \isactrlbold {\isasymcdot}\ \isaconst{rga{\isachardot}{\kern0pt}cpPair}\ {\isacharparenleft}{\kern0pt}\isaconst{rga{\isachardot}{\kern0pt}cpSnd}\ \isabound{k}{\isacharparenright}{\kern0pt}\ {\isacharparenleft}{\kern0pt}\isaconst{rga{\isachardot}{\kern0pt}cpFst}\ {\isacharparenleft}{\kern0pt}\isaconst{rga{\isachardot}{\kern0pt}cpFst}\ \isabound{k}{\isacharparenright}{\kern0pt}{\isacharparenright}{\kern0pt}\ \isactrlbold {\isasymcdot}\ \isaconst{rga{\isachardot}{\kern0pt}cpSnd}\ {\isacharparenleft}{\kern0pt}\isaconst{rga{\isachardot}{\kern0pt}cpFst}\ \isabound{k}{\isacharparenright}{\kern0pt}\ \isactrlbold {\isasymnoteq}\ \isactrlbold {\isadigit{0}}{\isacharparenright}{\kern0pt}\ {\isasymlongrightarrow}\ \isavar{ent}\ \isabound{{\isasymDelta}}\ {\isacharparenleft}{\kern0pt}\isaconst{rga{\isachardot}{\kern0pt}ndAllT}\ {\isacharparenleft}{\kern0pt}\isaconst{fo{\isacharunderscore}{\kern0pt}struct{\isachardot}{\kern0pt}cz{\isacharunderscore}{\kern0pt}NT}\ \isavar{sAll}\ {\isacharparenleft}{\kern0pt}{\isasymlambda}\isabound{x}\ \isabound{e}{\isachardot}{\kern0pt}\ \isavar{sPair}\ {\isacharparenleft}{\kern0pt}\isavar{sPair}\ \isabound{x}\ \isabound{x}{\isacharparenright}{\kern0pt}\ {\isacharparenleft}{\kern0pt}\isavar{sPair}\ \isabound{x}\ \isabound{e}{\isacharparenright}{\kern0pt}{\isacharparenright}{\kern0pt}\ {\isacharparenleft}{\kern0pt}\isaconst{kur{\isacharunderscore}{\kern0pt}fo{\isachardot}{\kern0pt}zsx{\isacharunderscore}{\kern0pt}At}\ \isavar{sEq}\ \isavar{sMem}\ \isavar{sAll}\ \isavar{sPair}\ \isavar{sUni}\ \isavar{sSep}\ \isavar{sEmp}\ \isavar{sRep}{\isacharparenright}{\kern0pt}{\isacharparenright}{\kern0pt}\ {\isacharparenleft}{\kern0pt}\isaconst{rga{\isachardot}{\kern0pt}cpSnd}\ \isabound{k}{\isacharparenright}{\kern0pt}{\isacharparenright}{\kern0pt}\ {\isasymlongrightarrow}\ \isavar{ent}\ \isabound{{\isasymDelta}}\ {\isacharparenleft}{\kern0pt}\isaconst{rga{\isachardot}{\kern0pt}cmp}\ {\isacharparenleft}{\kern0pt}\isaconst{rga{\isachardot}{\kern0pt}validChkD}\ {\isacharparenleft}{\kern0pt}\isaconst{rga{\isachardot}{\kern0pt}drvChkIdxG}\ \isavar{Es}{\isacharparenright}{\kern0pt}{\isacharparenright}{\kern0pt}\ \isactrlbold {\isasymcdot}\ {\isacharparenleft}{\kern0pt}\isactrlbold S\ \isabound{k}{\isacharparenright}{\kern0pt}\ \isactrlbold {\isasymcdot}\ {\isacharparenleft}{\kern0pt}\isactrlbold S\ \isabound{k}{\isacharparenright}{\kern0pt}\ \isactrlbold {\isacharequal}{\kern0pt}\ \isactrlbold n\isaconst{Suc}\ {\isadigit{0}}{\isacharparenright}{\kern0pt}\ {\isasymlongrightarrow}\ \isavar{ent}\ \isabound{{\isasymDelta}}\ {\isacharparenleft}{\kern0pt}\isaconst{fo{\isacharunderscore}{\kern0pt}struct{\isachardot}{\kern0pt}cz{\isacharunderscore}{\kern0pt}NT}\ \isavar{sAll}\ {\isacharparenleft}{\kern0pt}{\isasymlambda}\isabound{x}\ \isabound{e}{\isachardot}{\kern0pt}\ \isavar{sPair}\ {\isacharparenleft}{\kern0pt}\isavar{sPair}\ \isabound{x}\ \isabound{x}{\isacharparenright}{\kern0pt}\ {\isacharparenleft}{\kern0pt}\isavar{sPair}\ \isabound{x}\ \isabound{e}{\isacharparenright}{\kern0pt}{\isacharparenright}{\kern0pt}\ {\isacharparenleft}{\kern0pt}\isaconst{kur{\isacharunderscore}{\kern0pt}fo{\isachardot}{\kern0pt}zsx{\isacharunderscore}{\kern0pt}At}\ \isavar{sEq}\ \isavar{sMem}\ \isavar{sAll}\ \isavar{sPair}\ \isavar{sUni}\ \isavar{sSep}\ \isavar{sEmp}\ \isavar{sRep}{\isacharparenright}{\kern0pt}\ \isactrlbold {\isasymcdot}\ \isaconst{rga{\isachardot}{\kern0pt}cpFst}\ \isabound{k}{\isacharparenright}{\kern0pt}{\isasymrbrakk}\ {\isasymLongrightarrow}\ \isavar{ent}\ {\isasymemptyset}\ {\isacharparenleft}{\kern0pt}\isaconst{rga{\isachardot}{\kern0pt}ConOf}\ {\isacharparenleft}{\kern0pt}\isaconst{rga{\isachardot}{\kern0pt}iChkD}\ {\isacharparenleft}{\kern0pt}\isaconst{rga{\isachardot}{\kern0pt}drvChkIdxG}\ \isavar{Es}{\isacharparenright}{\kern0pt}{\isacharparenright}{\kern0pt}\ \isaconst{rga{\isachardot}{\kern0pt}cz{\isacharunderscore}{\kern0pt}badE}{\isacharparenright}{\kern0pt}}%
}%
\SNIP{Hybrids-Paper-Statements:thm:satx-All-0+1-0}{%
\isakeywordONE{thm}\isamarkupfalse%
\ satx{\isacharunderscore}{\kern0pt}All{\isacharunderscore}{\kern0pt}{\isadigit{0}}%
\isanewline%
}%
\SNIP{Hybrids-Paper-Statements:thm:satx-All-0+1-1}{%
\isa{\isaconst{kur{\isacharunderscore}{\kern0pt}fo{\isacharunderscore}{\kern0pt}nind}\ \isavar{sS}\ \isavar{sEq}\ \isavar{sMem}\ \isavar{sAll}\ \isavar{W}\ \isavar{HS}\ \isavar{ent}\ \isavar{sPair}\ \isavar{sUni}\ \isavar{sSep}\ \isavar{sEmp}\ \isavar{sRep}\ {\isasymLongrightarrow}\ \isavar{ent}\ {\isacharbraceleft}{\kern0pt}{\isacharbar}{\kern0pt}{\isacharbar}{\kern0pt}{\isacharbraceright}{\kern0pt}\ {\isacharparenleft}{\kern0pt}\isaconst{fo{\isacharunderscore}{\kern0pt}struct{\isachardot}{\kern0pt}satx{\isacharunderscore}{\kern0pt}axAll}\ \isavar{sAll}\ {\isacharparenleft}{\kern0pt}{\isasymlambda}\isabound{x}\ \isabound{e}{\isachardot}{\kern0pt}\ \isavar{sPair}\ {\isacharparenleft}{\kern0pt}\isavar{sPair}\ \isabound{x}\ \isabound{x}{\isacharparenright}{\kern0pt}\ {\isacharparenleft}{\kern0pt}\isavar{sPair}\ \isabound{x}\ \isabound{e}{\isacharparenright}{\kern0pt}{\isacharparenright}{\kern0pt}\ {\isacharparenleft}{\kern0pt}\isaconst{kur{\isacharunderscore}{\kern0pt}fo{\isachardot}{\kern0pt}zsx{\isacharunderscore}{\kern0pt}At}\ \isavar{sEq}\ \isavar{sMem}\ \isavar{sAll}\ \isavar{sPair}\ \isavar{sUni}\ \isavar{sSep}\ \isavar{sEmp}\ \isavar{sRep}{\isacharparenright}{\kern0pt}{\isacharparenright}{\kern0pt}}%
}%
\SNIP{Hybrids-Paper-Statements:thm:satx-Eq-0+1-0}{%
\isakeywordONE{thm}\isamarkupfalse%
\ satx{\isacharunderscore}{\kern0pt}Eq{\isacharunderscore}{\kern0pt}{\isadigit{0}}%
\isanewline%
}%
\SNIP{Hybrids-Paper-Statements:thm:satx-Eq-0+1-1}{%
\isa{\isaconst{kur{\isacharunderscore}{\kern0pt}fo{\isacharunderscore}{\kern0pt}nind}\ \isavar{sS}\ \isavar{sEq}\ \isavar{sMem}\ \isavar{sAll}\ \isavar{W}\ \isavar{HS}\ \isavar{ent}\ \isavar{sPair}\ \isavar{sUni}\ \isavar{sSep}\ \isavar{sEmp}\ \isavar{sRep}\ {\isasymLongrightarrow}\ \isavar{ent}\ {\isacharbraceleft}{\kern0pt}{\isacharbar}{\kern0pt}{\isacharbar}{\kern0pt}{\isacharbraceright}{\kern0pt}\ {\isacharparenleft}{\kern0pt}\isaconst{kur{\isacharunderscore}{\kern0pt}fo{\isachardot}{\kern0pt}satx{\isacharunderscore}{\kern0pt}axEq}\ \isavar{sEq}\ \isavar{sMem}\ \isavar{sAll}\ \isavar{sPair}\ \isavar{sUni}\ \isavar{sSep}\ \isavar{sEmp}\ \isavar{sRep}{\isacharparenright}{\kern0pt}}%
}%
\SNIP{Hybrids-Paper-Statements:thm:satx-In-0+1-0}{%
\isakeywordONE{thm}\isamarkupfalse%
\ satx{\isacharunderscore}{\kern0pt}In{\isacharunderscore}{\kern0pt}{\isadigit{0}}%
\isanewline%
}%
\SNIP{Hybrids-Paper-Statements:thm:satx-In-0+1-1}{%
\isa{\isaconst{kur{\isacharunderscore}{\kern0pt}fo{\isacharunderscore}{\kern0pt}nind}\ \isavar{sS}\ \isavar{sEq}\ \isavar{sMem}\ \isavar{sAll}\ \isavar{W}\ \isavar{HS}\ \isavar{ent}\ \isavar{sPair}\ \isavar{sUni}\ \isavar{sSep}\ \isavar{sEmp}\ \isavar{sRep}\ {\isasymLongrightarrow}\ \isavar{ent}\ {\isacharbraceleft}{\kern0pt}{\isacharbar}{\kern0pt}{\isacharbar}{\kern0pt}{\isacharbraceright}{\kern0pt}\ {\isacharparenleft}{\kern0pt}\isaconst{kur{\isacharunderscore}{\kern0pt}fo{\isachardot}{\kern0pt}satx{\isacharunderscore}{\kern0pt}axIn}\ \isavar{sEq}\ \isavar{sMem}\ \isavar{sAll}\ \isavar{sPair}\ \isavar{sUni}\ \isavar{sSep}\ \isavar{sEmp}\ \isavar{sRep}{\isacharparenright}{\kern0pt}}%
}%
\SNIP{Hybrids-Paper-Statements:context:cz-zfa-inf+1-0}{%
\isakeywordONE{context}\isamarkupfalse%
\ cz{\isacharunderscore}{\kern0pt}zfa{\isacharunderscore}{\kern0pt}inf%
}%
\SNIP{Hybrids-Paper-Statements:thm:cz-arm-axInf+1-0}{%
\isakeywordONE{thm}\isamarkupfalse%
\ cz{\isacharunderscore}{\kern0pt}arm{\isacharunderscore}{\kern0pt}axInf%
\isanewline%
}%
\SNIP{Hybrids-Paper-Statements:thm:cz-arm-axInf+1-1}{%
\isa{\isaconst{cz{\isacharunderscore}{\kern0pt}zfa{\isacharunderscore}{\kern0pt}inf}\ \isavar{sS}\ \isavar{sEq}\ \isavar{sMem}\ \isavar{sAll}\ \isavar{W}\ \isavar{HS}\ \isavar{ent}\ \isavar{sPair}\ \isavar{sUni}\ \isavar{sSep}\ \isavar{sEmp}\ \isavar{sRep}\ \isavar{sPow}\ \isavar{sCh}\ \isavar{sOmg}\ {\isasymLongrightarrow}\ {\isasymforall}\isabound{{\isasymDelta}}\ \isabound{k}{\isachardot}{\kern0pt}\ \isaconst{wfcW}\ \isavar{W}\ \isabound{{\isasymDelta}}\ {\isasymlongrightarrow}\ {\isacharparenleft}{\kern0pt}{\isasymforall}\isabound{{\isasymphi}}{\isachardot}{\kern0pt}\ \isavar{ent}\ \isavar{Gk}\ \isabound{{\isasymphi}}\ {\isasymlongrightarrow}\ \isavar{ent}\ \isabound{{\isasymDelta}}\ \isabound{{\isasymphi}}{\isacharparenright}{\kern0pt}\ {\isasymlongrightarrow}\ \isaconst{wft}\ \isabound{k}\ {\isasymlongrightarrow}\ \isavar{ent}\ \isabound{{\isasymDelta}}\ {\isacharparenleft}{\kern0pt}\isabound{k}\ \isactrlbold N{\isacharparenright}{\kern0pt}\ {\isasymlongrightarrow}\ \isavar{ent}\ \isabound{{\isasymDelta}}\ {\isacharparenleft}{\kern0pt}\isaconst{rga{\isachardot}{\kern0pt}cmp}\ {\isacharparenleft}{\kern0pt}\isaconst{rga{\isachardot}{\kern0pt}cz{\isacharunderscore}{\kern0pt}axIdx}\ {\isacharparenleft}{\kern0pt}\isaconst{zf{\isacharunderscore}{\kern0pt}syntax{\isachardot}{\kern0pt}zf{\isacharunderscore}{\kern0pt}inf}\ {\isasymlbrace}\isaconst{roNot}{\isasymrbrace}\ {\isasymlbrace}\isaconst{roOr}{\isasymrbrace}\ {\isasymlbrace}\isaconst{roEq}{\isasymrbrace}\ {\isadigit{1}}{\isadigit{0}}\ {\isadigit{1}}{\isadigit{1}}{\isacharparenright}{\kern0pt}{\isacharparenright}{\kern0pt}\ \isactrlbold {\isasymcdot}\ \isaconst{rga{\isachardot}{\kern0pt}cpPair}\ {\isacharparenleft}{\kern0pt}\isaconst{rga{\isachardot}{\kern0pt}cpSnd}\ \isabound{k}{\isacharparenright}{\kern0pt}\ {\isacharparenleft}{\kern0pt}\isaconst{rga{\isachardot}{\kern0pt}cpFst}\ {\isacharparenleft}{\kern0pt}\isaconst{rga{\isachardot}{\kern0pt}cpFst}\ \isabound{k}{\isacharparenright}{\kern0pt}{\isacharparenright}{\kern0pt}\ \isactrlbold {\isasymcdot}\ \isaconst{rga{\isachardot}{\kern0pt}cpSnd}\ {\isacharparenleft}{\kern0pt}\isaconst{rga{\isachardot}{\kern0pt}cpFst}\ \isabound{k}{\isacharparenright}{\kern0pt}\ \isactrlbold {\isasymnoteq}\ \isactrlbold {\isadigit{0}}{\isacharparenright}{\kern0pt}\ {\isasymlongrightarrow}\ \isavar{ent}\ \isabound{{\isasymDelta}}\ {\isacharparenleft}{\kern0pt}\isaconst{rga{\isachardot}{\kern0pt}ndAllT}\ {\isacharparenleft}{\kern0pt}\isaconst{fo{\isacharunderscore}{\kern0pt}struct{\isachardot}{\kern0pt}cz{\isacharunderscore}{\kern0pt}NT}\ \isavar{sAll}\ {\isacharparenleft}{\kern0pt}{\isasymlambda}\isabound{x}\ \isabound{e}{\isachardot}{\kern0pt}\ \isavar{sPair}\ {\isacharparenleft}{\kern0pt}\isavar{sPair}\ \isabound{x}\ \isabound{x}{\isacharparenright}{\kern0pt}\ {\isacharparenleft}{\kern0pt}\isavar{sPair}\ \isabound{x}\ \isabound{e}{\isacharparenright}{\kern0pt}{\isacharparenright}{\kern0pt}\ {\isacharparenleft}{\kern0pt}\isaconst{kur{\isacharunderscore}{\kern0pt}fo{\isachardot}{\kern0pt}zsx{\isacharunderscore}{\kern0pt}At}\ \isavar{sEq}\ \isavar{sMem}\ \isavar{sAll}\ \isavar{sPair}\ \isavar{sUni}\ \isavar{sSep}\ \isavar{sEmp}\ \isavar{sRep}{\isacharparenright}{\kern0pt}{\isacharparenright}{\kern0pt}\ {\isacharparenleft}{\kern0pt}\isaconst{rga{\isachardot}{\kern0pt}cpSnd}\ \isabound{k}{\isacharparenright}{\kern0pt}{\isacharparenright}{\kern0pt}\ {\isasymlongrightarrow}\ \isavar{ent}\ \isabound{{\isasymDelta}}\ {\isacharparenleft}{\kern0pt}\isaconst{rga{\isachardot}{\kern0pt}cmp}\ {\isacharparenleft}{\kern0pt}\isaconst{rga{\isachardot}{\kern0pt}validChkD}\ \isavar{Dt}{\isacharparenright}{\kern0pt}\ \isactrlbold {\isasymcdot}\ {\isacharparenleft}{\kern0pt}\isactrlbold S\ \isabound{k}{\isacharparenright}{\kern0pt}\ \isactrlbold {\isasymcdot}\ {\isacharparenleft}{\kern0pt}\isactrlbold S\ \isabound{k}{\isacharparenright}{\kern0pt}\ \isactrlbold {\isacharequal}{\kern0pt}\ \isactrlbold n\isaconst{Suc}\ {\isadigit{0}}{\isacharparenright}{\kern0pt}\ {\isasymlongrightarrow}\ \isavar{ent}\ \isabound{{\isasymDelta}}\ {\isacharparenleft}{\kern0pt}\isaconst{fo{\isacharunderscore}{\kern0pt}struct{\isachardot}{\kern0pt}cz{\isacharunderscore}{\kern0pt}NT}\ \isavar{sAll}\ {\isacharparenleft}{\kern0pt}{\isasymlambda}\isabound{x}\ \isabound{e}{\isachardot}{\kern0pt}\ \isavar{sPair}\ {\isacharparenleft}{\kern0pt}\isavar{sPair}\ \isabound{x}\ \isabound{x}{\isacharparenright}{\kern0pt}\ {\isacharparenleft}{\kern0pt}\isavar{sPair}\ \isabound{x}\ \isabound{e}{\isacharparenright}{\kern0pt}{\isacharparenright}{\kern0pt}\ {\isacharparenleft}{\kern0pt}\isaconst{kur{\isacharunderscore}{\kern0pt}fo{\isachardot}{\kern0pt}zsx{\isacharunderscore}{\kern0pt}At}\ \isavar{sEq}\ \isavar{sMem}\ \isavar{sAll}\ \isavar{sPair}\ \isavar{sUni}\ \isavar{sSep}\ \isavar{sEmp}\ \isavar{sRep}{\isacharparenright}{\kern0pt}\ \isactrlbold {\isasymcdot}\ \isaconst{rga{\isachardot}{\kern0pt}cpFst}\ \isabound{k}{\isacharparenright}{\kern0pt}}%
}%
\SNIP{Hybrids-Paper-Statements:thm:cz-tblZFCS-ConE+1-0}{%
\isakeywordONE{thm}\isamarkupfalse%
\ cz{\isacharunderscore}{\kern0pt}tblZFCS{\isacharunderscore}{\kern0pt}ConE%
\isanewline%
}%
\SNIP{Hybrids-Paper-Statements:thm:cz-tblZFCS-ConE+1-1}{%
\isa{\isaconst{cz{\isacharunderscore}{\kern0pt}zfa{\isacharunderscore}{\kern0pt}inf}\ \isavar{sS}\ \isavar{sEq}\ \isavar{sMem}\ \isavar{sAll}\ \isavar{W}\ \isavar{HS}\ \isavar{ent}\ \isavar{sPair}\ \isavar{sUni}\ \isavar{sSep}\ \isavar{sEmp}\ \isavar{sRep}\ \isavar{sPow}\ \isavar{sCh}\ \isavar{sOmg}\ {\isasymLongrightarrow}\ \isavar{ent}\ {\isasymemptyset}\ {\isacharparenleft}{\kern0pt}\isaconst{rga{\isachardot}{\kern0pt}ConOf}\ {\isacharparenleft}{\kern0pt}\isaconst{rga{\isachardot}{\kern0pt}iChkD}\ {\isacharparenleft}{\kern0pt}\isaconst{rga{\isachardot}{\kern0pt}drvChkIdxG}\ \isaconst{rga{\isachardot}{\kern0pt}cz{\isacharunderscore}{\kern0pt}tblZFCS}{\isacharparenright}{\kern0pt}{\isacharparenright}{\kern0pt}\ \isaconst{rga{\isachardot}{\kern0pt}cz{\isacharunderscore}{\kern0pt}badE}{\isacharparenright}{\kern0pt}}%
}%
\SNIP{Hybrids-Paper-Statements:thm:cz-tblZFX-arms+1-0}{%
\isakeywordONE{thm}\isamarkupfalse%
\ cz{\isacharunderscore}{\kern0pt}tblZFX{\isacharunderscore}{\kern0pt}arms%
\isanewline%
}%
\SNIP{Hybrids-Paper-Statements:thm:cz-tblZFX-arms+1-1}{%
\isa{{\isasymlbrakk}\isaconst{cz{\isacharunderscore}{\kern0pt}zfa{\isacharunderscore}{\kern0pt}inf}\ \isavar{sS}\ \isavar{sEq}\ \isavar{sMem}\ \isavar{sAll}\ \isavar{W}\ \isavar{HS}\ \isavar{ent}\ \isavar{sPair}\ \isavar{sUni}\ \isavar{sSep}\ \isavar{sEmp}\ \isavar{sRep}\ \isavar{sPow}\ \isavar{sCh}\ \isavar{sOmg}{\isacharsemicolon}{\kern0pt}\ \isavar{E}\ {\isasymin}\ \isaconst{set}\ {\isacharparenleft}{\kern0pt}{\isacharparenleft}{\kern0pt}\isaconst{rga{\isachardot}{\kern0pt}cz{\isacharunderscore}{\kern0pt}tbl{\isadigit{1}}{\isadigit{7}}X}\ {\isacharat}{\kern0pt}\ \isaconst{rga{\isachardot}{\kern0pt}cz{\isacharunderscore}{\kern0pt}axBlkX}{\isacharparenright}{\kern0pt}\ {\isacharat}{\kern0pt}\ {\isacharbrackleft}{\kern0pt}\isaconst{rga{\isachardot}{\kern0pt}cz{\isacharunderscore}{\kern0pt}axIdx}\ {\isacharparenleft}{\kern0pt}\isaconst{zf{\isacharunderscore}{\kern0pt}syntax{\isachardot}{\kern0pt}zf{\isacharunderscore}{\kern0pt}ac}\ {\isasymlbrace}\isaconst{roNot}{\isasymrbrace}\ {\isasymlbrace}\isaconst{roOr}{\isasymrbrace}\ {\isasymlbrace}\isaconst{roEq}{\isasymrbrace}\ {\isadigit{1}}{\isadigit{0}}\ {\isadigit{1}}{\isadigit{1}}{\isacharparenright}{\kern0pt}{\isacharbrackright}{\kern0pt}{\isacharparenright}{\kern0pt}{\isasymrbrakk}\ {\isasymLongrightarrow}\ {\isasymforall}\isabound{{\isasymDelta}}\ \isabound{k}{\isachardot}{\kern0pt}\ \isaconst{wfcW}\ \isavar{W}\ \isabound{{\isasymDelta}}\ {\isasymlongrightarrow}\ {\isacharparenleft}{\kern0pt}{\isasymforall}\isabound{{\isasymphi}}{\isachardot}{\kern0pt}\ \isavar{ent}\ \isavar{Gk}\ \isabound{{\isasymphi}}\ {\isasymlongrightarrow}\ \isavar{ent}\ \isabound{{\isasymDelta}}\ \isabound{{\isasymphi}}{\isacharparenright}{\kern0pt}\ {\isasymlongrightarrow}\ \isaconst{wft}\ \isabound{k}\ {\isasymlongrightarrow}\ \isavar{ent}\ \isabound{{\isasymDelta}}\ {\isacharparenleft}{\kern0pt}\isabound{k}\ \isactrlbold N{\isacharparenright}{\kern0pt}\ {\isasymlongrightarrow}\ \isavar{ent}\ \isabound{{\isasymDelta}}\ {\isacharparenleft}{\kern0pt}\isaconst{rga{\isachardot}{\kern0pt}cmp}\ \isavar{E}\ \isactrlbold {\isasymcdot}\ \isaconst{rga{\isachardot}{\kern0pt}cpPair}\ {\isacharparenleft}{\kern0pt}\isaconst{rga{\isachardot}{\kern0pt}cpSnd}\ \isabound{k}{\isacharparenright}{\kern0pt}\ {\isacharparenleft}{\kern0pt}\isaconst{rga{\isachardot}{\kern0pt}cpFst}\ {\isacharparenleft}{\kern0pt}\isaconst{rga{\isachardot}{\kern0pt}cpFst}\ \isabound{k}{\isacharparenright}{\kern0pt}{\isacharparenright}{\kern0pt}\ \isactrlbold {\isasymcdot}\ \isaconst{rga{\isachardot}{\kern0pt}cpSnd}\ {\isacharparenleft}{\kern0pt}\isaconst{rga{\isachardot}{\kern0pt}cpFst}\ \isabound{k}{\isacharparenright}{\kern0pt}\ \isactrlbold {\isasymnoteq}\ \isactrlbold {\isadigit{0}}{\isacharparenright}{\kern0pt}\ {\isasymlongrightarrow}\ \isavar{ent}\ \isabound{{\isasymDelta}}\ {\isacharparenleft}{\kern0pt}\isaconst{rga{\isachardot}{\kern0pt}ndAllT}\ {\isacharparenleft}{\kern0pt}\isaconst{fo{\isacharunderscore}{\kern0pt}struct{\isachardot}{\kern0pt}cz{\isacharunderscore}{\kern0pt}NT}\ \isavar{sAll}\ {\isacharparenleft}{\kern0pt}{\isasymlambda}\isabound{x}\ \isabound{e}{\isachardot}{\kern0pt}\ \isavar{sPair}\ {\isacharparenleft}{\kern0pt}\isavar{sPair}\ \isabound{x}\ \isabound{x}{\isacharparenright}{\kern0pt}\ {\isacharparenleft}{\kern0pt}\isavar{sPair}\ \isabound{x}\ \isabound{e}{\isacharparenright}{\kern0pt}{\isacharparenright}{\kern0pt}\ {\isacharparenleft}{\kern0pt}\isaconst{kur{\isacharunderscore}{\kern0pt}fo{\isachardot}{\kern0pt}zsx{\isacharunderscore}{\kern0pt}At}\ \isavar{sEq}\ \isavar{sMem}\ \isavar{sAll}\ \isavar{sPair}\ \isavar{sUni}\ \isavar{sSep}\ \isavar{sEmp}\ \isavar{sRep}{\isacharparenright}{\kern0pt}{\isacharparenright}{\kern0pt}\ {\isacharparenleft}{\kern0pt}\isaconst{rga{\isachardot}{\kern0pt}cpSnd}\ \isabound{k}{\isacharparenright}{\kern0pt}{\isacharparenright}{\kern0pt}\ {\isasymlongrightarrow}\ \isavar{ent}\ \isabound{{\isasymDelta}}\ {\isacharparenleft}{\kern0pt}\isaconst{rga{\isachardot}{\kern0pt}cmp}\ {\isacharparenleft}{\kern0pt}\isaconst{rga{\isachardot}{\kern0pt}validChkD}\ \isavar{Dt}{\isacharparenright}{\kern0pt}\ \isactrlbold {\isasymcdot}\ {\isacharparenleft}{\kern0pt}\isactrlbold S\ \isabound{k}{\isacharparenright}{\kern0pt}\ \isactrlbold {\isasymcdot}\ {\isacharparenleft}{\kern0pt}\isactrlbold S\ \isabound{k}{\isacharparenright}{\kern0pt}\ \isactrlbold {\isacharequal}{\kern0pt}\ \isactrlbold n\isaconst{Suc}\ {\isadigit{0}}{\isacharparenright}{\kern0pt}\ {\isasymlongrightarrow}\ \isavar{ent}\ \isabound{{\isasymDelta}}\ {\isacharparenleft}{\kern0pt}\isaconst{fo{\isacharunderscore}{\kern0pt}struct{\isachardot}{\kern0pt}cz{\isacharunderscore}{\kern0pt}NT}\ \isavar{sAll}\ {\isacharparenleft}{\kern0pt}{\isasymlambda}\isabound{x}\ \isabound{e}{\isachardot}{\kern0pt}\ \isavar{sPair}\ {\isacharparenleft}{\kern0pt}\isavar{sPair}\ \isabound{x}\ \isabound{x}{\isacharparenright}{\kern0pt}\ {\isacharparenleft}{\kern0pt}\isavar{sPair}\ \isabound{x}\ \isabound{e}{\isacharparenright}{\kern0pt}{\isacharparenright}{\kern0pt}\ {\isacharparenleft}{\kern0pt}\isaconst{kur{\isacharunderscore}{\kern0pt}fo{\isachardot}{\kern0pt}zsx{\isacharunderscore}{\kern0pt}At}\ \isavar{sEq}\ \isavar{sMem}\ \isavar{sAll}\ \isavar{sPair}\ \isavar{sUni}\ \isavar{sSep}\ \isavar{sEmp}\ \isavar{sRep}{\isacharparenright}{\kern0pt}\ \isactrlbold {\isasymcdot}\ \isaconst{rga{\isachardot}{\kern0pt}cpFst}\ \isabound{k}{\isacharparenright}{\kern0pt}}%
}%
\SNIP{Hybrids-Paper-Statements:thm:gtgc-ConE+1-0}{%
\isakeywordONE{thm}\isamarkupfalse%
\ gtgc{\isacharunderscore}{\kern0pt}ConE%
\isanewline%
}%
\SNIP{Hybrids-Paper-Statements:thm:gtgc-ConE+1-1}{%
\isa{{\isasymlbrakk}\isaconst{cz{\isacharunderscore}{\kern0pt}zfa{\isacharunderscore}{\kern0pt}inf}\ \isavar{sS}\ \isavar{sEq}\ \isavar{sMem}\ \isavar{sAll}\ \isavar{W}\ \isavar{HS}\ \isavar{ent}\ \isavar{sPair}\ \isavar{sUni}\ \isavar{sSep}\ \isavar{sEmp}\ \isavar{sRep}\ \isavar{sPow}\ \isavar{sCh}\ \isavar{sOmg}{\isacharsemicolon}{\kern0pt}\ {\isasymAnd}\isabound{{\isasymphi}}{\isachardot}{\kern0pt}\ \isabound{{\isasymphi}}\ {\isasymin}\ \isaconst{set}\ \isavar{Ps}\ {\isasymLongrightarrow}\ \isaconst{zf{\isacharunderscore}{\kern0pt}syntax{\isachardot}{\kern0pt}zz{\isacharunderscore}{\kern0pt}zwf}\ {\isasymlbrace}\isaconst{roNot}{\isasymrbrace}\ {\isasymlbrace}\isaconst{roOr}{\isasymrbrace}\ {\isasymlbrace}\isaconst{roEq}{\isasymrbrace}\ {\isadigit{1}}{\isadigit{0}}\ {\isadigit{1}}{\isadigit{1}}\ \isabound{{\isasymphi}}\ {\isasymand}\ \isaconst{Syntax{\isacharunderscore}{\kern0pt}Term{\isachardot}{\kern0pt}closed}\ \isabound{{\isasymphi}}\ {\isasymand}\ {\isacharparenleft}{\kern0pt}{\isasymforall}\isabound{{\isasymDelta}}{\isachardot}{\kern0pt}\ \isaconst{wfcW}\ \isavar{W}\ \isabound{{\isasymDelta}}\ {\isasymlongrightarrow}\ \isavar{ent}\ \isabound{{\isasymDelta}}\ {\isacharparenleft}{\kern0pt}\isaconst{gset{\isacharunderscore}{\kern0pt}ops{\isachardot}{\kern0pt}gz{\isacharunderscore}{\kern0pt}tr}\ \isavar{sEq}\ \isavar{sMem}\ \isavar{sAll}\ \isabound{{\isasymphi}}{\isacharparenright}{\kern0pt}{\isacharparenright}{\kern0pt}{\isasymrbrakk}\ {\isasymLongrightarrow}\ \isavar{ent}\ {\isasymemptyset}\ {\isacharparenleft}{\kern0pt}\isaconst{rga{\isachardot}{\kern0pt}ConOf}\ {\isacharparenleft}{\kern0pt}\isaconst{rga{\isachardot}{\kern0pt}iChkD}\ {\isacharparenleft}{\kern0pt}\isaconst{rga{\isachardot}{\kern0pt}drvChkIdxG}\ {\isacharparenleft}{\kern0pt}\isaconst{rga{\isachardot}{\kern0pt}gtgc{\isacharunderscore}{\kern0pt}tbl}\ \isavar{Ps}{\isacharparenright}{\kern0pt}{\isacharparenright}{\kern0pt}{\isacharparenright}{\kern0pt}\ \isaconst{rga{\isachardot}{\kern0pt}cz{\isacharunderscore}{\kern0pt}badE}{\isacharparenright}{\kern0pt}}%
}%
\SNIP{Hybrids-Paper-Statements:context:gms-psig+1-0}{%
\isakeywordONE{context}\isamarkupfalse%
\ gms{\isacharunderscore}{\kern0pt}psig%
}%
\SNIP{Hybrids-Paper-Statements:thm:e-subO+1-0}{%
\isakeywordONE{thm}\isamarkupfalse%
\ e{\isacharunderscore}{\kern0pt}subO%
\isanewline%
}%
\SNIP{Hybrids-Paper-Statements:thm:e-subO+1-1}{%
\isa{\isaconst{gms{\isacharunderscore}{\kern0pt}psig}\ \isavar{sC}\ \isavar{sT}\ \isavar{sTE}\ \isavar{sE}\ \isavar{sEE}\ \isavar{sExt}\ \isavar{sEmp}\ \isavar{stT}\ \isavar{stO}\ \isavar{sVr}\ \isavar{jsT}\ \isavar{jsO}\ \isavar{jV}\ \isavar{jlT}\ \isavar{jlO}\ \isavar{jiT}\ \isavar{jiO}\ \isavar{ji{\isadigit{2}}O}\ \isavar{eT}\ \isavar{eO}\ {\isasymLongrightarrow}\ \isavar{eO}\ {\isacharparenleft}{\kern0pt}\isavar{jsO}\ \isavar{{\isasymsigma}}\ \isavar{a}{\isacharparenright}{\kern0pt}\ {\isacharequal}{\kern0pt}\ \isavar{stO}\ {\isacharparenleft}{\kern0pt}{\isasymlambda}\isabound{i}{\isachardot}{\kern0pt}\ \isavar{eO}\ {\isacharparenleft}{\kern0pt}\isavar{{\isasymsigma}}\ \isabound{i}{\isacharparenright}{\kern0pt}{\isacharparenright}{\kern0pt}\ {\isacharparenleft}{\kern0pt}\isavar{eO}\ \isavar{a}{\isacharparenright}{\kern0pt}}%
}%
\SNIP{Hybrids-Paper-Statements:thm:e-subT+1-0}{%
\isakeywordONE{thm}\isamarkupfalse%
\ e{\isacharunderscore}{\kern0pt}subT%
\isanewline%
}%
\SNIP{Hybrids-Paper-Statements:thm:e-subT+1-1}{%
\isa{\isaconst{gms{\isacharunderscore}{\kern0pt}psig}\ \isavar{sC}\ \isavar{sT}\ \isavar{sTE}\ \isavar{sE}\ \isavar{sEE}\ \isavar{sExt}\ \isavar{sEmp}\ \isavar{stT}\ \isavar{stO}\ \isavar{sVr}\ \isavar{jsT}\ \isavar{jsO}\ \isavar{jV}\ \isavar{jlT}\ \isavar{jlO}\ \isavar{jiT}\ \isavar{jiO}\ \isavar{ji{\isadigit{2}}O}\ \isavar{eT}\ \isavar{eO}\ {\isasymLongrightarrow}\ \isavar{eT}\ {\isacharparenleft}{\kern0pt}\isavar{jsT}\ \isavar{{\isasymsigma}}\ \isavar{A}{\isacharparenright}{\kern0pt}\ {\isacharequal}{\kern0pt}\ \isavar{stT}\ {\isacharparenleft}{\kern0pt}{\isasymlambda}\isabound{i}{\isachardot}{\kern0pt}\ \isavar{eO}\ {\isacharparenleft}{\kern0pt}\isavar{{\isasymsigma}}\ \isabound{i}{\isacharparenright}{\kern0pt}{\isacharparenright}{\kern0pt}\ {\isacharparenleft}{\kern0pt}\isavar{eT}\ \isavar{A}{\isacharparenright}{\kern0pt}}%
}%
\SNIP{Hybrids-Paper-Statements:thm:e-var+1-0}{%
\isakeywordONE{thm}\isamarkupfalse%
\ e{\isacharunderscore}{\kern0pt}var%
\isanewline%
}%
\SNIP{Hybrids-Paper-Statements:thm:e-var+1-1}{%
\isa{\isaconst{gms{\isacharunderscore}{\kern0pt}psig}\ \isavar{sC}\ \isavar{sT}\ \isavar{sTE}\ \isavar{sE}\ \isavar{sEE}\ \isavar{sExt}\ \isavar{sEmp}\ \isavar{stT}\ \isavar{stO}\ \isavar{sVr}\ \isavar{jsT}\ \isavar{jsO}\ \isavar{jV}\ \isavar{jlT}\ \isavar{jlO}\ \isavar{jiT}\ \isavar{jiO}\ \isavar{ji{\isadigit{2}}O}\ \isavar{eT}\ \isavar{eO}\ {\isasymLongrightarrow}\ \isavar{eO}\ {\isacharparenleft}{\kern0pt}\isavar{jV}\ \isavar{i}{\isacharparenright}{\kern0pt}\ {\isacharequal}{\kern0pt}\ \isavar{sVr}\ \isavar{i}}%
}%
\SNIP{Hybrids-Paper-Statements:thm:gms-MEq-id+1-0}{%
\isakeywordONE{thm}\isamarkupfalse%
\ gms{\isacharunderscore}{\kern0pt}MEq{\isacharunderscore}{\kern0pt}id%
\isanewline%
}%
\SNIP{Hybrids-Paper-Statements:thm:gms-MEq-id+1-1}{%
\isa{{\isasymlbrakk}\isaconst{gms{\isacharunderscore}{\kern0pt}psig}\ \isavar{sC}\ \isavar{sT}\ \isavar{sTE}\ \isavar{sE}\ \isavar{sEE}\ \isavar{sExt}\ \isavar{sEmp}\ \isavar{stT}\ \isavar{stO}\ \isavar{sVr}\ \isavar{jsT}\ \isavar{jsO}\ \isavar{jV}\ \isavar{jlT}\ \isavar{jlO}\ \isavar{jiT}\ \isavar{jiO}\ \isavar{ji{\isadigit{2}}O}\ \isavar{eT}\ \isavar{eO}{\isacharsemicolon}{\kern0pt}\ \isaconst{gms{\isacharunderscore}{\kern0pt}psig{\isachardot}{\kern0pt}gms{\isacharunderscore}{\kern0pt}iCtx}\ \isavar{sC}\ \isavar{sT}\ \isavar{sTE}\ \isavar{sE}\ \isavar{sEE}\ \isavar{stT}\ \isavar{eT}\ \isavar{{\isasymGamma}}{\isasymrbrakk}\ {\isasymLongrightarrow}\ \isaconst{gms{\isacharunderscore}{\kern0pt}psig{\isachardot}{\kern0pt}gms{\isacharunderscore}{\kern0pt}MEq}\ \isavar{sC}\ \isavar{sT}\ \isavar{sE}\ \isavar{sEE}\ \isavar{stT}\ \isavar{eT}\ {\isacharparenleft}{\kern0pt}\isaconst{gms{\isacharunderscore}{\kern0pt}psig{\isachardot}{\kern0pt}gms{\isacharunderscore}{\kern0pt}eC}\ \isavar{sExt}\ \isavar{sEmp}\ \isavar{eT}\ \isavar{{\isasymGamma}}{\isacharparenright}{\kern0pt}\ \isavar{sVr}\ \isavar{sVr}\ \isavar{{\isasymGamma}}}%
}%
\SNIP{Hybrids-Paper-Statements:thm:gms-MEq-refl1+1-0}{%
\isakeywordONE{thm}\isamarkupfalse%
\ gms{\isacharunderscore}{\kern0pt}MEq{\isacharunderscore}{\kern0pt}refl{\isadigit{1}}%
\isanewline%
}%
\SNIP{Hybrids-Paper-Statements:thm:gms-MEq-refl1+1-1}{%
\isa{{\isasymlbrakk}\isaconst{gms{\isacharunderscore}{\kern0pt}psig}\ \isavar{sC}\ \isavar{sT}\ \isavar{sTE}\ \isavar{sE}\ \isavar{sEE}\ \isavar{sExt}\ \isavar{sEmp}\ \isavar{stT}\ \isavar{stO}\ \isavar{sVr}\ \isavar{jsT}\ \isavar{jsO}\ \isavar{jV}\ \isavar{jlT}\ \isavar{jlO}\ \isavar{jiT}\ \isavar{jiO}\ \isavar{ji{\isadigit{2}}O}\ \isavar{eT}\ \isavar{eO}{\isacharsemicolon}{\kern0pt}\ \isaconst{gms{\isacharunderscore}{\kern0pt}psig{\isachardot}{\kern0pt}gms{\isacharunderscore}{\kern0pt}MEq}\ \isavar{sC}\ \isavar{sT}\ \isavar{sE}\ \isavar{sEE}\ \isavar{stT}\ \isavar{eT}\ \isavar{{\isasymDelta}}\ \isavar{{\isasymtau}}\ \isavar{{\isasymtau}{\isacharprime}{\kern0pt}}\ \isavar{{\isasymGamma}}{\isasymrbrakk}\ {\isasymLongrightarrow}\ \isaconst{gms{\isacharunderscore}{\kern0pt}psig{\isachardot}{\kern0pt}gms{\isacharunderscore}{\kern0pt}MEq}\ \isavar{sC}\ \isavar{sT}\ \isavar{sE}\ \isavar{sEE}\ \isavar{stT}\ \isavar{eT}\ \isavar{{\isasymDelta}}\ \isavar{{\isasymtau}}\ \isavar{{\isasymtau}}\ \isavar{{\isasymGamma}}}%
}%
\SNIP{Hybrids-Paper-Statements:thm:gms-MEq-refl2+1-0}{%
\isakeywordONE{thm}\isamarkupfalse%
\ gms{\isacharunderscore}{\kern0pt}MEq{\isacharunderscore}{\kern0pt}refl{\isadigit{2}}%
\isanewline%
}%
\SNIP{Hybrids-Paper-Statements:thm:gms-MEq-refl2+1-1}{%
\isa{{\isasymlbrakk}\isaconst{gms{\isacharunderscore}{\kern0pt}psig}\ \isavar{sC}\ \isavar{sT}\ \isavar{sTE}\ \isavar{sE}\ \isavar{sEE}\ \isavar{sExt}\ \isavar{sEmp}\ \isavar{stT}\ \isavar{stO}\ \isavar{sVr}\ \isavar{jsT}\ \isavar{jsO}\ \isavar{jV}\ \isavar{jlT}\ \isavar{jlO}\ \isavar{jiT}\ \isavar{jiO}\ \isavar{ji{\isadigit{2}}O}\ \isavar{eT}\ \isavar{eO}{\isacharsemicolon}{\kern0pt}\ \isaconst{gms{\isacharunderscore}{\kern0pt}psig{\isachardot}{\kern0pt}gms{\isacharunderscore}{\kern0pt}MEq}\ \isavar{sC}\ \isavar{sT}\ \isavar{sE}\ \isavar{sEE}\ \isavar{stT}\ \isavar{eT}\ \isavar{{\isasymDelta}}\ \isavar{{\isasymtau}}\ \isavar{{\isasymtau}{\isacharprime}{\kern0pt}}\ \isavar{{\isasymGamma}}{\isasymrbrakk}\ {\isasymLongrightarrow}\ \isaconst{gms{\isacharunderscore}{\kern0pt}psig{\isachardot}{\kern0pt}gms{\isacharunderscore}{\kern0pt}MEq}\ \isavar{sC}\ \isavar{sT}\ \isavar{sE}\ \isavar{sEE}\ \isavar{stT}\ \isavar{eT}\ \isavar{{\isasymDelta}}\ \isavar{{\isasymtau}{\isacharprime}{\kern0pt}}\ \isavar{{\isasymtau}{\isacharprime}{\kern0pt}}\ \isavar{{\isasymGamma}}}%
}%
\SNIP{Hybrids-Paper-Statements:thm:gms-MEq-sym+1-0}{%
\isakeywordONE{thm}\isamarkupfalse%
\ gms{\isacharunderscore}{\kern0pt}MEq{\isacharunderscore}{\kern0pt}sym%
\isanewline%
}%
\SNIP{Hybrids-Paper-Statements:thm:gms-MEq-sym+1-1}{%
\isa{{\isasymlbrakk}\isaconst{gms{\isacharunderscore}{\kern0pt}psig}\ \isavar{sC}\ \isavar{sT}\ \isavar{sTE}\ \isavar{sE}\ \isavar{sEE}\ \isavar{sExt}\ \isavar{sEmp}\ \isavar{stT}\ \isavar{stO}\ \isavar{sVr}\ \isavar{jsT}\ \isavar{jsO}\ \isavar{jV}\ \isavar{jlT}\ \isavar{jlO}\ \isavar{jiT}\ \isavar{jiO}\ \isavar{ji{\isadigit{2}}O}\ \isavar{eT}\ \isavar{eO}{\isacharsemicolon}{\kern0pt}\ \isaconst{gms{\isacharunderscore}{\kern0pt}psig{\isachardot}{\kern0pt}gms{\isacharunderscore}{\kern0pt}MEq}\ \isavar{sC}\ \isavar{sT}\ \isavar{sE}\ \isavar{sEE}\ \isavar{stT}\ \isavar{eT}\ \isavar{{\isasymDelta}}\ \isavar{{\isasymtau}}\ \isavar{{\isasymtau}{\isacharprime}{\kern0pt}}\ \isavar{{\isasymGamma}}{\isasymrbrakk}\ {\isasymLongrightarrow}\ \isaconst{gms{\isacharunderscore}{\kern0pt}psig{\isachardot}{\kern0pt}gms{\isacharunderscore}{\kern0pt}MEq}\ \isavar{sC}\ \isavar{sT}\ \isavar{sE}\ \isavar{sEE}\ \isavar{stT}\ \isavar{eT}\ \isavar{{\isasymDelta}}\ \isavar{{\isasymtau}{\isacharprime}{\kern0pt}}\ \isavar{{\isasymtau}}\ \isavar{{\isasymGamma}}}%
}%
\SNIP{Hybrids-Paper-Statements:thm:gms-MEq-up+1-0}{%
\isakeywordONE{thm}\isamarkupfalse%
\ gms{\isacharunderscore}{\kern0pt}MEq{\isacharunderscore}{\kern0pt}up%
\isanewline%
}%
\SNIP{Hybrids-Paper-Statements:thm:gms-MEq-up+1-1}{%
\isa{{\isasymlbrakk}\isaconst{gms{\isacharunderscore}{\kern0pt}psig}\ \isavar{sC}\ \isavar{sT}\ \isavar{sTE}\ \isavar{sE}\ \isavar{sEE}\ \isavar{sExt}\ \isavar{sEmp}\ \isavar{stT}\ \isavar{stO}\ \isavar{sVr}\ \isavar{jsT}\ \isavar{jsO}\ \isavar{jV}\ \isavar{jlT}\ \isavar{jlO}\ \isavar{jiT}\ \isavar{jiO}\ \isavar{ji{\isadigit{2}}O}\ \isavar{eT}\ \isavar{eO}{\isacharsemicolon}{\kern0pt}\ \isaconst{gms{\isacharunderscore}{\kern0pt}psig{\isachardot}{\kern0pt}gms{\isacharunderscore}{\kern0pt}MEq}\ \isavar{sC}\ \isavar{sT}\ \isavar{sE}\ \isavar{sEE}\ \isavar{stT}\ \isavar{eT}\ \isavar{{\isasymTheta}}\ \isavar{{\isasymrho}}\ \isavar{{\isasymrho}{\isacharprime}{\kern0pt}}\ \isavar{{\isasymGamma}}{\isacharsemicolon}{\kern0pt}\ \isaconst{gms{\isacharunderscore}{\kern0pt}psig{\isachardot}{\kern0pt}gms{\isacharunderscore}{\kern0pt}iTy}\ \isavar{sC}\ \isavar{sT}\ \isavar{sTE}\ \isavar{sE}\ \isavar{sEE}\ \isavar{stT}\ \isavar{eT}\ \isavar{{\isasymGamma}}\ \isavar{A}{\isasymrbrakk}\ {\isasymLongrightarrow}\ \isaconst{gms{\isacharunderscore}{\kern0pt}psig{\isachardot}{\kern0pt}gms{\isacharunderscore}{\kern0pt}MEq}\ \isavar{sC}\ \isavar{sT}\ \isavar{sE}\ \isavar{sEE}\ \isavar{stT}\ \isavar{eT}\ {\isacharparenleft}{\kern0pt}\isavar{sExt}\ {\isacharparenleft}{\kern0pt}\isaconst{gms{\isacharunderscore}{\kern0pt}psig{\isachardot}{\kern0pt}gms{\isacharunderscore}{\kern0pt}dT}\ \isavar{stT}\ \isavar{eT}\ \isavar{{\isasymrho}}\ \isavar{A}{\isacharparenright}{\kern0pt}\ \isavar{{\isasymTheta}}{\isacharparenright}{\kern0pt}\ {\isacharparenleft}{\kern0pt}\isaconst{gms{\isacharunderscore}{\kern0pt}tgt{\isachardot}{\kern0pt}gms{\isacharunderscore}{\kern0pt}sup}\ \isavar{stO}\ \isavar{sVr}\ \isavar{{\isasymrho}}{\isacharparenright}{\kern0pt}\ {\isacharparenleft}{\kern0pt}\isaconst{gms{\isacharunderscore}{\kern0pt}tgt{\isachardot}{\kern0pt}gms{\isacharunderscore}{\kern0pt}sup}\ \isavar{stO}\ \isavar{sVr}\ \isavar{{\isasymrho}{\isacharprime}{\kern0pt}}{\isacharparenright}{\kern0pt}\ {\isacharparenleft}{\kern0pt}\isavar{A}\ {\isacharhash}{\kern0pt}\ \isavar{{\isasymGamma}}{\isacharparenright}{\kern0pt}}%
}%
\SNIP{Hybrids-Paper-Statements:thm:gms-MS-nth+1-0}{%
\isakeywordONE{thm}\isamarkupfalse%
\ gms{\isacharunderscore}{\kern0pt}MS{\isacharunderscore}{\kern0pt}nth%
\isanewline%
}%
\SNIP{Hybrids-Paper-Statements:thm:gms-MS-nth+1-1}{%
\isa{{\isasymlbrakk}\isaconst{gms{\isacharunderscore}{\kern0pt}psig}\ \isavar{sC}\ \isavar{sT}\ \isavar{sTE}\ \isavar{sE}\ \isavar{sEE}\ \isavar{sExt}\ \isavar{sEmp}\ \isavar{stT}\ \isavar{stO}\ \isavar{sVr}\ \isavar{jsT}\ \isavar{jsO}\ \isavar{jV}\ \isavar{jlT}\ \isavar{jlO}\ \isavar{jiT}\ \isavar{jiO}\ \isavar{ji{\isadigit{2}}O}\ \isavar{eT}\ \isavar{eO}{\isacharsemicolon}{\kern0pt}\ \isaconst{gms{\isacharunderscore}{\kern0pt}psig{\isachardot}{\kern0pt}gms{\isacharunderscore}{\kern0pt}MS}\ \isavar{sT}\ \isavar{sE}\ \isavar{sEE}\ \isavar{stT}\ \isavar{eT}\ \isavar{{\isasymDelta}}\ \isavar{{\isasymtau}}\ \isavar{{\isasymtau}{\isacharprime}{\kern0pt}}\ \isavar{{\isasymGamma}}{\isacharsemicolon}{\kern0pt}\ \isavar{i}\ {\isacharless}{\kern0pt}\ \isaconst{length}\ \isavar{{\isasymGamma}}{\isasymrbrakk}\ {\isasymLongrightarrow}\ \isavar{sE}\ \isavar{{\isasymDelta}}\ {\isacharparenleft}{\kern0pt}\isavar{{\isasymtau}}\ \isavar{i}{\isacharparenright}{\kern0pt}\ {\isacharparenleft}{\kern0pt}\isaconst{gms{\isacharunderscore}{\kern0pt}psig{\isachardot}{\kern0pt}gms{\isacharunderscore}{\kern0pt}dT}\ \isavar{stT}\ \isavar{eT}\ {\isacharparenleft}{\kern0pt}{\isasymlambda}\isabound{j}{\isachardot}{\kern0pt}\ \isavar{{\isasymtau}}\ {\isacharparenleft}{\kern0pt}\isaconst{Suc}\ \isavar{i}\ {\isacharplus}{\kern0pt}\ \isabound{j}{\isacharparenright}{\kern0pt}{\isacharparenright}{\kern0pt}\ {\isacharparenleft}{\kern0pt}\isavar{{\isasymGamma}}\ {\isacharbang}{\kern0pt}\ \isavar{i}{\isacharparenright}{\kern0pt}{\isacharparenright}{\kern0pt}}%
}%
\SNIP{Hybrids-Paper-Statements:thm:gms-dT-inst+1-0}{%
\isakeywordONE{thm}\isamarkupfalse%
\ gms{\isacharunderscore}{\kern0pt}dT{\isacharunderscore}{\kern0pt}inst%
\isanewline%
}%
\SNIP{Hybrids-Paper-Statements:thm:gms-dT-inst+1-1}{%
\isa{\isaconst{gms{\isacharunderscore}{\kern0pt}psig}\ \isavar{sC}\ \isavar{sT}\ \isavar{sTE}\ \isavar{sE}\ \isavar{sEE}\ \isavar{sExt}\ \isavar{sEmp}\ \isavar{stT}\ \isavar{stO}\ \isavar{sVr}\ \isavar{jsT}\ \isavar{jsO}\ \isavar{jV}\ \isavar{jlT}\ \isavar{jlO}\ \isavar{jiT}\ \isavar{jiO}\ \isavar{ji{\isadigit{2}}O}\ \isavar{eT}\ \isavar{eO}\ {\isasymLongrightarrow}\ \isaconst{gms{\isacharunderscore}{\kern0pt}psig{\isachardot}{\kern0pt}gms{\isacharunderscore}{\kern0pt}dT}\ \isavar{stT}\ \isavar{eT}\ \isavar{{\isasymtau}}\ {\isacharparenleft}{\kern0pt}\isavar{jiT}\ \isavar{a}\ \isavar{B}{\isacharparenright}{\kern0pt}\ {\isacharequal}{\kern0pt}\ \isaconst{gms{\isacharunderscore}{\kern0pt}psig{\isachardot}{\kern0pt}gms{\isacharunderscore}{\kern0pt}dT}\ \isavar{stT}\ \isavar{eT}\ {\isacharparenleft}{\kern0pt}\isaconst{case{\isacharunderscore}{\kern0pt}nat}\ {\isacharparenleft}{\kern0pt}\isaconst{gms{\isacharunderscore}{\kern0pt}psig{\isachardot}{\kern0pt}gms{\isacharunderscore}{\kern0pt}dO}\ \isavar{stO}\ \isavar{eO}\ \isavar{{\isasymtau}}\ \isavar{a}{\isacharparenright}{\kern0pt}\ \isavar{{\isasymtau}}{\isacharparenright}{\kern0pt}\ \isavar{B}}%
}%
\SNIP{Hybrids-Paper-Statements:thm:gms-i-eqMorEl+1-0}{%
\isakeywordONE{thm}\isamarkupfalse%
\ gms{\isacharunderscore}{\kern0pt}i{\isacharunderscore}{\kern0pt}eqMorEl%
\isanewline%
}%
\SNIP{Hybrids-Paper-Statements:thm:gms-i-eqMorEl+1-1}{%
\isa{{\isasymlbrakk}\isaconst{gms{\isacharunderscore}{\kern0pt}psig}\ \isavar{sC}\ \isavar{sT}\ \isavar{sTE}\ \isavar{sE}\ \isavar{sEE}\ \isavar{sExt}\ \isavar{sEmp}\ \isavar{stT}\ \isavar{stO}\ \isavar{sVr}\ \isavar{jsT}\ \isavar{jsO}\ \isavar{jV}\ \isavar{jlT}\ \isavar{jlO}\ \isavar{jiT}\ \isavar{jiO}\ \isavar{ji{\isadigit{2}}O}\ \isavar{eT}\ \isavar{eO}{\isacharsemicolon}{\kern0pt}\ \isaconst{gms{\isacharunderscore}{\kern0pt}psig{\isachardot}{\kern0pt}gms{\isacharunderscore}{\kern0pt}iEl}\ \isavar{sC}\ \isavar{sT}\ \isavar{sTE}\ \isavar{sE}\ \isavar{sEE}\ \isavar{stT}\ \isavar{stO}\ \isavar{eT}\ \isavar{eO}\ \isavar{{\isasymGamma}}\ \isavar{b}\ \isavar{B}{\isacharsemicolon}{\kern0pt}\ \isavar{k}\ {\isasymle}\ \isaconst{length}\ \isavar{{\isasymGamma}}{\isacharsemicolon}{\kern0pt}\ \isaconst{gms{\isacharunderscore}{\kern0pt}psig{\isachardot}{\kern0pt}gms{\isacharunderscore}{\kern0pt}iMor}\ \isavar{sC}\ \isavar{sT}\ \isavar{sE}\ \isavar{sEE}\ \isavar{stT}\ \isavar{stO}\ \isavar{eT}\ \isavar{eO}\ \isavar{{\isasymDelta}}\ {\isacharparenleft}{\kern0pt}{\isasymlambda}\isabound{i}{\isachardot}{\kern0pt}\ \isavar{{\isasymsigma}}\ {\isacharparenleft}{\kern0pt}\isavar{k}\ {\isacharplus}{\kern0pt}\ \isabound{i}{\isacharparenright}{\kern0pt}{\isacharparenright}{\kern0pt}\ {\isacharparenleft}{\kern0pt}\isaconst{drop}\ \isavar{k}\ \isavar{{\isasymGamma}}{\isacharparenright}{\kern0pt}{\isacharsemicolon}{\kern0pt}\ {\isasymAnd}\isabound{i}{\isachardot}{\kern0pt}\ \isaconst{Suc}\ \isabound{i}\ {\isacharless}{\kern0pt}\ \isavar{k}\ {\isasymLongrightarrow}\ \isaconst{gms{\isacharunderscore}{\kern0pt}psig{\isachardot}{\kern0pt}gms{\isacharunderscore}{\kern0pt}iTy}\ \isavar{sC}\ \isavar{sT}\ \isavar{sTE}\ \isavar{sE}\ \isavar{sEE}\ \isavar{stT}\ \isavar{eT}\ {\isacharparenleft}{\kern0pt}\isaconst{drop}\ {\isacharparenleft}{\kern0pt}\isaconst{Suc}\ \isabound{i}{\isacharparenright}{\kern0pt}\ \isavar{{\isasymGamma}}{\isacharparenright}{\kern0pt}\ {\isacharparenleft}{\kern0pt}\isavar{{\isasymGamma}}\ {\isacharbang}{\kern0pt}\ \isabound{i}{\isacharparenright}{\kern0pt}{\isacharsemicolon}{\kern0pt}\ {\isasymAnd}\isabound{i}{\isachardot}{\kern0pt}\ \isabound{i}\ {\isacharless}{\kern0pt}\ \isavar{k}\ {\isasymLongrightarrow}\ \isaconst{gms{\isacharunderscore}{\kern0pt}psig{\isachardot}{\kern0pt}gms{\isacharunderscore}{\kern0pt}iElEq}\ \isavar{sC}\ \isavar{sT}\ \isavar{sTE}\ \isavar{sE}\ \isavar{sEE}\ \isavar{stT}\ \isavar{stO}\ \isavar{eT}\ \isavar{eO}\ \isavar{{\isasymDelta}}\ {\isacharparenleft}{\kern0pt}\isavar{{\isasymsigma}}\ \isabound{i}{\isacharparenright}{\kern0pt}\ {\isacharparenleft}{\kern0pt}\isavar{{\isasymsigma}{\isacharprime}{\kern0pt}}\ \isabound{i}{\isacharparenright}{\kern0pt}\ {\isacharparenleft}{\kern0pt}\isavar{jsT}\ {\isacharparenleft}{\kern0pt}{\isasymlambda}\isabound{j}{\isachardot}{\kern0pt}\ \isavar{{\isasymsigma}}\ {\isacharparenleft}{\kern0pt}\isaconst{Suc}\ {\isacharparenleft}{\kern0pt}\isabound{i}\ {\isacharplus}{\kern0pt}\ \isabound{j}{\isacharparenright}{\kern0pt}{\isacharparenright}{\kern0pt}{\isacharparenright}{\kern0pt}\ {\isacharparenleft}{\kern0pt}\isavar{{\isasymGamma}}\ {\isacharbang}{\kern0pt}\ \isabound{i}{\isacharparenright}{\kern0pt}{\isacharparenright}{\kern0pt}{\isacharsemicolon}{\kern0pt}\ {\isasymAnd}\isabound{i}{\isachardot}{\kern0pt}\ \isavar{k}\ {\isasymle}\ \isabound{i}\ {\isasymLongrightarrow}\ \isavar{{\isasymsigma}{\isacharprime}{\kern0pt}}\ \isabound{i}\ {\isacharequal}{\kern0pt}\ \isavar{{\isasymsigma}}\ \isabound{i}{\isasymrbrakk}\ {\isasymLongrightarrow}\ \isaconst{gms{\isacharunderscore}{\kern0pt}psig{\isachardot}{\kern0pt}gms{\isacharunderscore}{\kern0pt}iElEq}\ \isavar{sC}\ \isavar{sT}\ \isavar{sTE}\ \isavar{sE}\ \isavar{sEE}\ \isavar{stT}\ \isavar{stO}\ \isavar{eT}\ \isavar{eO}\ \isavar{{\isasymDelta}}\ {\isacharparenleft}{\kern0pt}\isavar{jsO}\ \isavar{{\isasymsigma}}\ \isavar{b}{\isacharparenright}{\kern0pt}\ {\isacharparenleft}{\kern0pt}\isavar{jsO}\ \isavar{{\isasymsigma}{\isacharprime}{\kern0pt}}\ \isavar{b}{\isacharparenright}{\kern0pt}\ {\isacharparenleft}{\kern0pt}\isavar{jsT}\ \isavar{{\isasymsigma}}\ \isavar{B}{\isacharparenright}{\kern0pt}}%
}%
\SNIP{Hybrids-Paper-Statements:thm:gms-i-hyp+1-0}{%
\isakeywordONE{thm}\isamarkupfalse%
\ gms{\isacharunderscore}{\kern0pt}i{\isacharunderscore}{\kern0pt}hyp%
\isanewline%
}%
\SNIP{Hybrids-Paper-Statements:thm:gms-i-hyp+1-1}{%
\isa{{\isasymlbrakk}\isaconst{gms{\isacharunderscore}{\kern0pt}psig}\ \isavar{sC}\ \isavar{sT}\ \isavar{sTE}\ \isavar{sE}\ \isavar{sEE}\ \isavar{sExt}\ \isavar{sEmp}\ \isavar{stT}\ \isavar{stO}\ \isavar{sVr}\ \isavar{jsT}\ \isavar{jsO}\ \isavar{jV}\ \isavar{jlT}\ \isavar{jlO}\ \isavar{jiT}\ \isavar{jiO}\ \isavar{ji{\isadigit{2}}O}\ \isavar{eT}\ \isavar{eO}{\isacharsemicolon}{\kern0pt}\ \isaconst{gms{\isacharunderscore}{\kern0pt}psig{\isachardot}{\kern0pt}gms{\isacharunderscore}{\kern0pt}iTy}\ \isavar{sC}\ \isavar{sT}\ \isavar{sTE}\ \isavar{sE}\ \isavar{sEE}\ \isavar{stT}\ \isavar{eT}\ \isavar{{\isasymGamma}}\ \isavar{A}{\isasymrbrakk}\ {\isasymLongrightarrow}\ \isaconst{gms{\isacharunderscore}{\kern0pt}psig{\isachardot}{\kern0pt}gms{\isacharunderscore}{\kern0pt}iEl}\ \isavar{sC}\ \isavar{sT}\ \isavar{sTE}\ \isavar{sE}\ \isavar{sEE}\ \isavar{stT}\ \isavar{stO}\ \isavar{eT}\ \isavar{eO}\ {\isacharparenleft}{\kern0pt}\isavar{A}\ {\isacharhash}{\kern0pt}\ \isavar{{\isasymGamma}}{\isacharparenright}{\kern0pt}\ {\isacharparenleft}{\kern0pt}\isavar{jV}\ {\isadigit{0}}{\isacharparenright}{\kern0pt}\ {\isacharparenleft}{\kern0pt}\isavar{jlT}\ \isavar{A}{\isacharparenright}{\kern0pt}}%
}%
\SNIP{Hybrids-Paper-Statements:thm:gms-i-instTy+1-0}{%
\isakeywordONE{thm}\isamarkupfalse%
\ gms{\isacharunderscore}{\kern0pt}i{\isacharunderscore}{\kern0pt}instTy%
\isanewline%
}%
\SNIP{Hybrids-Paper-Statements:thm:gms-i-instTy+1-1}{%
\isa{{\isasymlbrakk}\isaconst{gms{\isacharunderscore}{\kern0pt}psig}\ \isavar{sC}\ \isavar{sT}\ \isavar{sTE}\ \isavar{sE}\ \isavar{sEE}\ \isavar{sExt}\ \isavar{sEmp}\ \isavar{stT}\ \isavar{stO}\ \isavar{sVr}\ \isavar{jsT}\ \isavar{jsO}\ \isavar{jV}\ \isavar{jlT}\ \isavar{jlO}\ \isavar{jiT}\ \isavar{jiO}\ \isavar{ji{\isadigit{2}}O}\ \isavar{eT}\ \isavar{eO}{\isacharsemicolon}{\kern0pt}\ \isaconst{gms{\isacharunderscore}{\kern0pt}psig{\isachardot}{\kern0pt}gms{\isacharunderscore}{\kern0pt}iEl}\ \isavar{sC}\ \isavar{sT}\ \isavar{sTE}\ \isavar{sE}\ \isavar{sEE}\ \isavar{stT}\ \isavar{stO}\ \isavar{eT}\ \isavar{eO}\ \isavar{{\isasymGamma}}\ \isavar{a}\ \isavar{A}{\isacharsemicolon}{\kern0pt}\ \isaconst{gms{\isacharunderscore}{\kern0pt}psig{\isachardot}{\kern0pt}gms{\isacharunderscore}{\kern0pt}iTy}\ \isavar{sC}\ \isavar{sT}\ \isavar{sTE}\ \isavar{sE}\ \isavar{sEE}\ \isavar{stT}\ \isavar{eT}\ {\isacharparenleft}{\kern0pt}\isavar{A}\ {\isacharhash}{\kern0pt}\ \isavar{{\isasymGamma}}{\isacharparenright}{\kern0pt}\ \isavar{B}{\isasymrbrakk}\ {\isasymLongrightarrow}\ \isaconst{gms{\isacharunderscore}{\kern0pt}psig{\isachardot}{\kern0pt}gms{\isacharunderscore}{\kern0pt}iTy}\ \isavar{sC}\ \isavar{sT}\ \isavar{sTE}\ \isavar{sE}\ \isavar{sEE}\ \isavar{stT}\ \isavar{eT}\ \isavar{{\isasymGamma}}\ {\isacharparenleft}{\kern0pt}\isavar{jiT}\ \isavar{a}\ \isavar{B}{\isacharparenright}{\kern0pt}}%
}%
\SNIP{Hybrids-Paper-Statements:thm:gms-read-El+1-0}{%
\isakeywordONE{thm}\isamarkupfalse%
\ gms{\isacharunderscore}{\kern0pt}read{\isacharunderscore}{\kern0pt}El%
\isanewline%
}%
\SNIP{Hybrids-Paper-Statements:thm:gms-read-El+1-1}{%
\isa{{\isasymlbrakk}\isaconst{gms{\isacharunderscore}{\kern0pt}psig}\ \isavar{sC}\ \isavar{sT}\ \isavar{sTE}\ \isavar{sE}\ \isavar{sEE}\ \isavar{sExt}\ \isavar{sEmp}\ \isavar{stT}\ \isavar{stO}\ \isavar{sVr}\ \isavar{jsT}\ \isavar{jsO}\ \isavar{jV}\ \isavar{jlT}\ \isavar{jlO}\ \isavar{jiT}\ \isavar{jiO}\ \isavar{ji{\isadigit{2}}O}\ \isavar{eT}\ \isavar{eO}{\isacharsemicolon}{\kern0pt}\ \isaconst{gms{\isacharunderscore}{\kern0pt}psig{\isachardot}{\kern0pt}gms{\isacharunderscore}{\kern0pt}iCtx}\ \isavar{sC}\ \isavar{sT}\ \isavar{sTE}\ \isavar{sE}\ \isavar{sEE}\ \isavar{stT}\ \isavar{eT}\ \isavar{{\isasymGamma}}{\isacharsemicolon}{\kern0pt}\ \isaconst{gms{\isacharunderscore}{\kern0pt}psig{\isachardot}{\kern0pt}gms{\isacharunderscore}{\kern0pt}iEl}\ \isavar{sC}\ \isavar{sT}\ \isavar{sTE}\ \isavar{sE}\ \isavar{sEE}\ \isavar{stT}\ \isavar{stO}\ \isavar{eT}\ \isavar{eO}\ \isavar{{\isasymGamma}}\ \isavar{a}\ \isavar{A}{\isasymrbrakk}\ {\isasymLongrightarrow}\ \isavar{sE}\ {\isacharparenleft}{\kern0pt}\isaconst{gms{\isacharunderscore}{\kern0pt}psig{\isachardot}{\kern0pt}gms{\isacharunderscore}{\kern0pt}eC}\ \isavar{sExt}\ \isavar{sEmp}\ \isavar{eT}\ \isavar{{\isasymGamma}}{\isacharparenright}{\kern0pt}\ {\isacharparenleft}{\kern0pt}\isavar{eO}\ \isavar{a}{\isacharparenright}{\kern0pt}\ {\isacharparenleft}{\kern0pt}\isavar{eT}\ \isavar{A}{\isacharparenright}{\kern0pt}}%
}%
\SNIP{Hybrids-Paper-Statements:thm:gms-read-ElEq+1-0}{%
\isakeywordONE{thm}\isamarkupfalse%
\ gms{\isacharunderscore}{\kern0pt}read{\isacharunderscore}{\kern0pt}ElEq%
\isanewline%
}%
\SNIP{Hybrids-Paper-Statements:thm:gms-read-ElEq+1-1}{%
\isa{{\isasymlbrakk}\isaconst{gms{\isacharunderscore}{\kern0pt}psig}\ \isavar{sC}\ \isavar{sT}\ \isavar{sTE}\ \isavar{sE}\ \isavar{sEE}\ \isavar{sExt}\ \isavar{sEmp}\ \isavar{stT}\ \isavar{stO}\ \isavar{sVr}\ \isavar{jsT}\ \isavar{jsO}\ \isavar{jV}\ \isavar{jlT}\ \isavar{jlO}\ \isavar{jiT}\ \isavar{jiO}\ \isavar{ji{\isadigit{2}}O}\ \isavar{eT}\ \isavar{eO}{\isacharsemicolon}{\kern0pt}\ \isaconst{gms{\isacharunderscore}{\kern0pt}psig{\isachardot}{\kern0pt}gms{\isacharunderscore}{\kern0pt}iCtx}\ \isavar{sC}\ \isavar{sT}\ \isavar{sTE}\ \isavar{sE}\ \isavar{sEE}\ \isavar{stT}\ \isavar{eT}\ \isavar{{\isasymGamma}}{\isacharsemicolon}{\kern0pt}\ \isaconst{gms{\isacharunderscore}{\kern0pt}psig{\isachardot}{\kern0pt}gms{\isacharunderscore}{\kern0pt}iElEq}\ \isavar{sC}\ \isavar{sT}\ \isavar{sTE}\ \isavar{sE}\ \isavar{sEE}\ \isavar{stT}\ \isavar{stO}\ \isavar{eT}\ \isavar{eO}\ \isavar{{\isasymGamma}}\ \isavar{a}\ \isavar{b}\ \isavar{A}{\isasymrbrakk}\ {\isasymLongrightarrow}\ \isavar{sEE}\ {\isacharparenleft}{\kern0pt}\isaconst{gms{\isacharunderscore}{\kern0pt}psig{\isachardot}{\kern0pt}gms{\isacharunderscore}{\kern0pt}eC}\ \isavar{sExt}\ \isavar{sEmp}\ \isavar{eT}\ \isavar{{\isasymGamma}}{\isacharparenright}{\kern0pt}\ {\isacharparenleft}{\kern0pt}\isavar{eO}\ \isavar{a}{\isacharparenright}{\kern0pt}\ {\isacharparenleft}{\kern0pt}\isavar{eO}\ \isavar{b}{\isacharparenright}{\kern0pt}\ {\isacharparenleft}{\kern0pt}\isavar{eT}\ \isavar{A}{\isacharparenright}{\kern0pt}}%
}%
\SNIP{Hybrids-Paper-Statements:thm:gms-read-Mor+1-0}{%
\isakeywordONE{thm}\isamarkupfalse%
\ gms{\isacharunderscore}{\kern0pt}read{\isacharunderscore}{\kern0pt}Mor%
\isanewline%
}%
\SNIP{Hybrids-Paper-Statements:thm:gms-read-Mor+1-1}{%
\isa{{\isasymlbrakk}\isaconst{gms{\isacharunderscore}{\kern0pt}psig}\ \isavar{sC}\ \isavar{sT}\ \isavar{sTE}\ \isavar{sE}\ \isavar{sEE}\ \isavar{sExt}\ \isavar{sEmp}\ \isavar{stT}\ \isavar{stO}\ \isavar{sVr}\ \isavar{jsT}\ \isavar{jsO}\ \isavar{jV}\ \isavar{jlT}\ \isavar{jlO}\ \isavar{jiT}\ \isavar{jiO}\ \isavar{ji{\isadigit{2}}O}\ \isavar{eT}\ \isavar{eO}{\isacharsemicolon}{\kern0pt}\ \isaconst{gms{\isacharunderscore}{\kern0pt}psig{\isachardot}{\kern0pt}gms{\isacharunderscore}{\kern0pt}iCtx}\ \isavar{sC}\ \isavar{sT}\ \isavar{sTE}\ \isavar{sE}\ \isavar{sEE}\ \isavar{stT}\ \isavar{eT}\ \isavar{{\isasymDelta}}{\isacharsemicolon}{\kern0pt}\ \isaconst{gms{\isacharunderscore}{\kern0pt}psig{\isachardot}{\kern0pt}gms{\isacharunderscore}{\kern0pt}iMor}\ \isavar{sC}\ \isavar{sT}\ \isavar{sE}\ \isavar{sEE}\ \isavar{stT}\ \isavar{stO}\ \isavar{eT}\ \isavar{eO}\ \isavar{{\isasymDelta}}\ \isavar{{\isasymsigma}}\ \isavar{{\isasymGamma}}{\isasymrbrakk}\ {\isasymLongrightarrow}\ \isaconst{gms{\isacharunderscore}{\kern0pt}psig{\isachardot}{\kern0pt}gms{\isacharunderscore}{\kern0pt}MEq}\ \isavar{sC}\ \isavar{sT}\ \isavar{sE}\ \isavar{sEE}\ \isavar{stT}\ \isavar{eT}\ {\isacharparenleft}{\kern0pt}\isaconst{gms{\isacharunderscore}{\kern0pt}psig{\isachardot}{\kern0pt}gms{\isacharunderscore}{\kern0pt}eC}\ \isavar{sExt}\ \isavar{sEmp}\ \isavar{eT}\ \isavar{{\isasymDelta}}{\isacharparenright}{\kern0pt}\ {\isacharparenleft}{\kern0pt}{\isasymlambda}\isabound{i}{\isachardot}{\kern0pt}\ \isavar{eO}\ {\isacharparenleft}{\kern0pt}\isavar{{\isasymsigma}}\ \isabound{i}{\isacharparenright}{\kern0pt}{\isacharparenright}{\kern0pt}\ {\isacharparenleft}{\kern0pt}{\isasymlambda}\isabound{i}{\isachardot}{\kern0pt}\ \isavar{eO}\ {\isacharparenleft}{\kern0pt}\isavar{{\isasymsigma}}\ \isabound{i}{\isacharparenright}{\kern0pt}{\isacharparenright}{\kern0pt}\ \isavar{{\isasymGamma}}}%
}%
\SNIP{Hybrids-Paper-Statements:thm:gms-read-Ok+1-0}{%
\isakeywordONE{thm}\isamarkupfalse%
\ gms{\isacharunderscore}{\kern0pt}read{\isacharunderscore}{\kern0pt}Ok%
\isanewline%
}%
\SNIP{Hybrids-Paper-Statements:thm:gms-read-Ok+1-1}{%
\isa{{\isasymlbrakk}\isaconst{gms{\isacharunderscore}{\kern0pt}psig}\ \isavar{sC}\ \isavar{sT}\ \isavar{sTE}\ \isavar{sE}\ \isavar{sEE}\ \isavar{sExt}\ \isavar{sEmp}\ \isavar{stT}\ \isavar{stO}\ \isavar{sVr}\ \isavar{jsT}\ \isavar{jsO}\ \isavar{jV}\ \isavar{jlT}\ \isavar{jlO}\ \isavar{jiT}\ \isavar{jiO}\ \isavar{ji{\isadigit{2}}O}\ \isavar{eT}\ \isavar{eO}{\isacharsemicolon}{\kern0pt}\ \isaconst{gms{\isacharunderscore}{\kern0pt}psig{\isachardot}{\kern0pt}gms{\isacharunderscore}{\kern0pt}iCtx}\ \isavar{sC}\ \isavar{sT}\ \isavar{sTE}\ \isavar{sE}\ \isavar{sEE}\ \isavar{stT}\ \isavar{eT}\ \isavar{{\isasymGamma}}{\isasymrbrakk}\ {\isasymLongrightarrow}\ \isavar{sC}\ {\isacharparenleft}{\kern0pt}\isaconst{gms{\isacharunderscore}{\kern0pt}psig{\isachardot}{\kern0pt}gms{\isacharunderscore}{\kern0pt}eC}\ \isavar{sExt}\ \isavar{sEmp}\ \isavar{eT}\ \isavar{{\isasymGamma}}{\isacharparenright}{\kern0pt}}%
}%
\SNIP{Hybrids-Paper-Statements:thm:gms-read-Ty+1-0}{%
\isakeywordONE{thm}\isamarkupfalse%
\ gms{\isacharunderscore}{\kern0pt}read{\isacharunderscore}{\kern0pt}Ty%
\isanewline%
}%
\SNIP{Hybrids-Paper-Statements:thm:gms-read-Ty+1-1}{%
\isa{{\isasymlbrakk}\isaconst{gms{\isacharunderscore}{\kern0pt}psig}\ \isavar{sC}\ \isavar{sT}\ \isavar{sTE}\ \isavar{sE}\ \isavar{sEE}\ \isavar{sExt}\ \isavar{sEmp}\ \isavar{stT}\ \isavar{stO}\ \isavar{sVr}\ \isavar{jsT}\ \isavar{jsO}\ \isavar{jV}\ \isavar{jlT}\ \isavar{jlO}\ \isavar{jiT}\ \isavar{jiO}\ \isavar{ji{\isadigit{2}}O}\ \isavar{eT}\ \isavar{eO}{\isacharsemicolon}{\kern0pt}\ \isaconst{gms{\isacharunderscore}{\kern0pt}psig{\isachardot}{\kern0pt}gms{\isacharunderscore}{\kern0pt}iCtx}\ \isavar{sC}\ \isavar{sT}\ \isavar{sTE}\ \isavar{sE}\ \isavar{sEE}\ \isavar{stT}\ \isavar{eT}\ \isavar{{\isasymGamma}}{\isacharsemicolon}{\kern0pt}\ \isaconst{gms{\isacharunderscore}{\kern0pt}psig{\isachardot}{\kern0pt}gms{\isacharunderscore}{\kern0pt}iTy}\ \isavar{sC}\ \isavar{sT}\ \isavar{sTE}\ \isavar{sE}\ \isavar{sEE}\ \isavar{stT}\ \isavar{eT}\ \isavar{{\isasymGamma}}\ \isavar{A}{\isasymrbrakk}\ {\isasymLongrightarrow}\ \isavar{sT}\ {\isacharparenleft}{\kern0pt}\isaconst{gms{\isacharunderscore}{\kern0pt}psig{\isachardot}{\kern0pt}gms{\isacharunderscore}{\kern0pt}eC}\ \isavar{sExt}\ \isavar{sEmp}\ \isavar{eT}\ \isavar{{\isasymGamma}}{\isacharparenright}{\kern0pt}\ {\isacharparenleft}{\kern0pt}\isavar{eT}\ \isavar{A}{\isacharparenright}{\kern0pt}}%
}%
\SNIP{Hybrids-Paper-Statements:context:fo-dom+1-0}{%
\isakeywordONE{context}\isamarkupfalse%
\ fo{\isacharunderscore}{\kern0pt}dom%
}%
\SNIP{Hybrids-Paper-Statements:thm:fd-allE-beta+1-0}{%
\isakeywordONE{thm}\isamarkupfalse%
\ fd{\isacharunderscore}{\kern0pt}allE{\isacharunderscore}{\kern0pt}beta%
\isanewline%
}%
\SNIP{Hybrids-Paper-Statements:thm:fd-allE-beta+1-1}{%
\isa{{\isasymlbrakk}\isaconst{fo{\isacharunderscore}{\kern0pt}dom}\ \isavar{W}\ \isavar{HS}\ \isavar{ent}\ \isavar{Dm}\ \isavar{Eq}\ \isavar{Qf}{\isacharsemicolon}{\kern0pt}\ \isavar{ent}\ \isavar{{\isasymGamma}}\ {\isacharparenleft}{\kern0pt}\isavar{Qf}\ {\isacharparenleft}{\kern0pt}\isactrlbold {\isasymlambda}\isavar{b}{\isacharparenright}{\kern0pt}{\isacharparenright}{\kern0pt}{\isacharsemicolon}{\kern0pt}\ \isavar{ent}\ \isavar{{\isasymGamma}}\ {\isacharparenleft}{\kern0pt}\isavar{Dm}\ \isavar{x}{\isacharparenright}{\kern0pt}{\isasymrbrakk}\ {\isasymLongrightarrow}\ \isavar{ent}\ \isavar{{\isasymGamma}}\ {\isacharparenleft}{\kern0pt}\isaconst{bsub}\ \isavar{x}\ \isavar{b}{\isacharparenright}{\kern0pt}}%
}%
\SNIP{Hybrids-Paper-Statements:thm:fd-and-TB+1-0}{%
\isakeywordONE{thm}\isamarkupfalse%
\ fd{\isacharunderscore}{\kern0pt}and{\isacharunderscore}{\kern0pt}TB%
\isanewline%
}%
\SNIP{Hybrids-Paper-Statements:thm:fd-and-TB+1-1}{%
\isa{{\isasymlbrakk}\isaconst{fo{\isacharunderscore}{\kern0pt}dom}\ \isavar{W}\ \isavar{HS}\ \isavar{ent}\ \isavar{Dm}\ \isavar{Eq}\ \isavar{Qf}{\isacharsemicolon}{\kern0pt}\ \isavar{ent}\ \isavar{{\isasymGamma}}\ {\isacharparenleft}{\kern0pt}\isavar{p}\ \isactrlbold B{\isacharparenright}{\kern0pt}{\isacharsemicolon}{\kern0pt}\ \isavar{ent}\ {\isacharparenleft}{\kern0pt}\isavar{p}\ {\isasymtriangleright}\ \isavar{{\isasymGamma}}{\isacharparenright}{\kern0pt}\ {\isacharparenleft}{\kern0pt}\isavar{q}\ \isactrlbold B{\isacharparenright}{\kern0pt}{\isasymrbrakk}\ {\isasymLongrightarrow}\ \isavar{ent}\ \isavar{{\isasymGamma}}\ {\isacharparenleft}{\kern0pt}\isavar{p}\ \isactrlbold {\isasymand}\ \isavar{q}\ \isactrlbold B{\isacharparenright}{\kern0pt}}%
}%
\SNIP{Hybrids-Paper-Statements:thm:fd-eq-trans+1-0}{%
\isakeywordONE{thm}\isamarkupfalse%
\ fd{\isacharunderscore}{\kern0pt}eq{\isacharunderscore}{\kern0pt}trans%
\isanewline%
}%
\SNIP{Hybrids-Paper-Statements:thm:fd-eq-trans+1-1}{%
\isa{{\isasymlbrakk}\isaconst{fo{\isacharunderscore}{\kern0pt}dom}\ \isavar{W}\ \isavar{HS}\ \isavar{ent}\ \isavar{Dm}\ \isavar{Eq}\ \isavar{Qf}{\isacharsemicolon}{\kern0pt}\ \isavar{ent}\ \isavar{{\isasymGamma}}\ {\isacharparenleft}{\kern0pt}\isavar{Eq}\ \isavar{a}\ \isavar{b}{\isacharparenright}{\kern0pt}{\isacharsemicolon}{\kern0pt}\ \isavar{ent}\ \isavar{{\isasymGamma}}\ {\isacharparenleft}{\kern0pt}\isavar{Eq}\ \isavar{b}\ \isavar{c}{\isacharparenright}{\kern0pt}{\isasymrbrakk}\ {\isasymLongrightarrow}\ \isavar{ent}\ \isavar{{\isasymGamma}}\ {\isacharparenleft}{\kern0pt}\isavar{Eq}\ \isavar{a}\ \isavar{c}{\isacharparenright}{\kern0pt}}%
}%
\SNIP{Hybrids-Paper-Statements:thm:fd-not-allI-beta+1-0}{%
\isakeywordONE{thm}\isamarkupfalse%
\ fd{\isacharunderscore}{\kern0pt}not{\isacharunderscore}{\kern0pt}allI{\isacharunderscore}{\kern0pt}beta%
\isanewline%
}%
\SNIP{Hybrids-Paper-Statements:thm:fd-not-allI-beta+1-1}{%
\isa{{\isasymlbrakk}\isaconst{fo{\isacharunderscore}{\kern0pt}dom}\ \isavar{W}\ \isavar{HS}\ \isavar{ent}\ \isavar{Dm}\ \isavar{Eq}\ \isavar{Qf}{\isacharsemicolon}{\kern0pt}\ \isavar{ent}\ \isavar{{\isasymGamma}}\ {\isacharparenleft}{\kern0pt}\isactrlbold {\isasymnot}\isaconst{bsub}\ \isavar{x}\ \isavar{b}{\isacharparenright}{\kern0pt}{\isacharsemicolon}{\kern0pt}\ \isavar{ent}\ \isavar{{\isasymGamma}}\ {\isacharparenleft}{\kern0pt}\isavar{Dm}\ \isavar{x}{\isacharparenright}{\kern0pt}{\isasymrbrakk}\ {\isasymLongrightarrow}\ \isavar{ent}\ \isavar{{\isasymGamma}}\ {\isacharparenleft}{\kern0pt}\isactrlbold {\isasymnot}\isavar{Qf}\ {\isacharparenleft}{\kern0pt}\isactrlbold {\isasymlambda}\isavar{b}{\isacharparenright}{\kern0pt}{\isacharparenright}{\kern0pt}}%
}%
\SNIP{Hybrids-Paper-Statements:thm:fd-wpI-all+1-0}{%
\isakeywordONE{thm}\isamarkupfalse%
\ fd{\isacharunderscore}{\kern0pt}wpI{\isacharunderscore}{\kern0pt}all%
\isanewline%
}%
\SNIP{Hybrids-Paper-Statements:thm:fd-wpI-all+1-1}{%
\isa{{\isasymlbrakk}\isaconst{fo{\isacharunderscore}{\kern0pt}dom}\ \isavar{W}\ \isavar{HS}\ \isavar{ent}\ \isavar{Dm}\ \isavar{Eq}\ \isavar{Qf}{\isacharsemicolon}{\kern0pt}\ \isaconst{wfcW}\ \isavar{W}\ \isavar{{\isasymGamma}}{\isacharsemicolon}{\kern0pt}\ {\isasymAnd}\isabound{{\isasymDelta}}\ \isabound{x}{\isachardot}{\kern0pt}\ {\isasymlbrakk}\isaconst{wfcW}\ \isavar{W}\ \isabound{{\isasymDelta}}{\isacharsemicolon}{\kern0pt}\ {\isasymAnd}\isabound{{\isasymphi}}{\isachardot}{\kern0pt}\ \isavar{ent}\ \isavar{{\isasymGamma}}\ \isabound{{\isasymphi}}\ {\isasymLongrightarrow}\ \isavar{ent}\ \isabound{{\isasymDelta}}\ \isabound{{\isasymphi}}{\isacharsemicolon}{\kern0pt}\ \isavar{ent}\ \isabound{{\isasymDelta}}\ {\isacharparenleft}{\kern0pt}\isavar{Dm}\ \isabound{x}{\isacharparenright}{\kern0pt}{\isasymrbrakk}\ {\isasymLongrightarrow}\ \isavar{ent}\ \isabound{{\isasymDelta}}\ {\isacharparenleft}{\kern0pt}\isaconst{bsub}\ \isabound{x}\ \isavar{b}{\isacharparenright}{\kern0pt}{\isasymrbrakk}\ {\isasymLongrightarrow}\ \isavar{ent}\ \isavar{{\isasymGamma}}\ {\isacharparenleft}{\kern0pt}\isavar{Qf}\ {\isacharparenleft}{\kern0pt}\isactrlbold {\isasymlambda}\isavar{b}{\isacharparenright}{\kern0pt}{\isacharparenright}{\kern0pt}}%
}%
\SNIP{Hybrids-Paper-Statements:thm:fd-wp-not-allE+1-0}{%
\isakeywordONE{thm}\isamarkupfalse%
\ fd{\isacharunderscore}{\kern0pt}wp{\isacharunderscore}{\kern0pt}not{\isacharunderscore}{\kern0pt}allE%
\isanewline%
}%
\SNIP{Hybrids-Paper-Statements:thm:fd-wp-not-allE+1-1}{%
\isa{{\isasymlbrakk}\isaconst{fo{\isacharunderscore}{\kern0pt}dom}\ \isavar{W}\ \isavar{HS}\ \isavar{ent}\ \isavar{Dm}\ \isavar{Eq}\ \isavar{Qf}{\isacharsemicolon}{\kern0pt}\ \isavar{ent}\ \isavar{{\isasymGamma}}\ {\isacharparenleft}{\kern0pt}\isactrlbold {\isasymnot}\isavar{Qf}\ {\isacharparenleft}{\kern0pt}\isactrlbold {\isasymlambda}\isavar{b}{\isacharparenright}{\kern0pt}{\isacharparenright}{\kern0pt}{\isacharsemicolon}{\kern0pt}\ \isaconst{wfcW}\ \isavar{W}\ \isavar{{\isasymGamma}}{\isacharsemicolon}{\kern0pt}\ {\isasymAnd}\isabound{{\isasymDelta}}\ \isabound{x}{\isachardot}{\kern0pt}\ {\isasymlbrakk}\isaconst{wfcW}\ \isavar{W}\ \isabound{{\isasymDelta}}{\isacharsemicolon}{\kern0pt}\ {\isasymAnd}\isabound{{\isasymphi}}{\isachardot}{\kern0pt}\ \isavar{ent}\ \isavar{{\isasymGamma}}\ \isabound{{\isasymphi}}\ {\isasymLongrightarrow}\ \isavar{ent}\ \isabound{{\isasymDelta}}\ \isabound{{\isasymphi}}{\isacharsemicolon}{\kern0pt}\ \isavar{ent}\ \isabound{{\isasymDelta}}\ {\isacharparenleft}{\kern0pt}\isavar{Dm}\ \isabound{x}{\isacharparenright}{\kern0pt}{\isacharsemicolon}{\kern0pt}\ \isavar{ent}\ \isabound{{\isasymDelta}}\ {\isacharparenleft}{\kern0pt}\isactrlbold {\isasymnot}\isaconst{bsub}\ \isabound{x}\ \isavar{b}{\isacharparenright}{\kern0pt}{\isasymrbrakk}\ {\isasymLongrightarrow}\ \isavar{ent}\ \isabound{{\isasymDelta}}\ \isavar{c}{\isasymrbrakk}\ {\isasymLongrightarrow}\ \isavar{ent}\ \isavar{{\isasymGamma}}\ \isavar{c}}%
}%
\SNIP{Hybrids-Paper-Statements:thm:zsx-sel2-1+1-0}{%
\isakeywordONE{thm}\isamarkupfalse%
\ zsx{\isacharunderscore}{\kern0pt}sel{\isadigit{2}}{\isacharunderscore}{\kern0pt}{\isadigit{1}}%
\isanewline%
}%
\SNIP{Hybrids-Paper-Statements:thm:zsx-sel2-1+1-1}{%
\isa{{\isasymlbrakk}\isaconst{fo{\isacharunderscore}{\kern0pt}dom}\ \isavar{W}\ \isavar{HS}\ \isavar{ent}\ \isavar{Dm}\ \isavar{Eq}\ \isavar{Qf}{\isacharsemicolon}{\kern0pt}\ \isavar{ent}\ \isavar{{\isasymGamma}}\ \isavar{g{\isadigit{1}}{\isachardot}{\kern0pt}{\isadigit{0}}}{\isacharsemicolon}{\kern0pt}\ \isavar{ent}\ \isavar{{\isasymGamma}}\ {\isacharparenleft}{\kern0pt}\isactrlbold {\isasymnot}\isavar{g{\isadigit{2}}{\isachardot}{\kern0pt}{\isadigit{0}}}{\isacharparenright}{\kern0pt}{\isacharsemicolon}{\kern0pt}\ \isavar{W}\ \isavar{g{\isadigit{1}}{\isachardot}{\kern0pt}{\isadigit{0}}}{\isacharsemicolon}{\kern0pt}\ \isavar{W}\ \isavar{g{\isadigit{2}}{\isachardot}{\kern0pt}{\isadigit{0}}}{\isacharsemicolon}{\kern0pt}\ \isavar{W}\ \isavar{M}{\isacharsemicolon}{\kern0pt}\ \isavar{W}\ \isavar{E}{\isasymrbrakk}\ {\isasymLongrightarrow}\ \isaconst{gcalc{\isacharunderscore}{\kern0pt}sig{\isachardot}{\kern0pt}zsx{\isacharunderscore}{\kern0pt}bic}\ \isavar{ent}\ \isavar{{\isasymGamma}}\ {\isacharparenleft}{\kern0pt}\isavar{g{\isadigit{1}}{\isachardot}{\kern0pt}{\isadigit{0}}}\ \isactrlbold {\isasymand}\ \isavar{M}\ \isactrlbold {\isasymor}\ \isavar{g{\isadigit{2}}{\isachardot}{\kern0pt}{\isadigit{0}}}\ \isactrlbold {\isasymand}\ \isavar{E}{\isacharparenright}{\kern0pt}\ \isavar{M}}%
}%
\SNIP{Hybrids-Paper-Statements:thm:zsx-sel2-2+1-0}{%
\isakeywordONE{thm}\isamarkupfalse%
\ zsx{\isacharunderscore}{\kern0pt}sel{\isadigit{2}}{\isacharunderscore}{\kern0pt}{\isadigit{2}}%
\isanewline%
}%
\SNIP{Hybrids-Paper-Statements:thm:zsx-sel2-2+1-1}{%
\isa{{\isasymlbrakk}\isaconst{fo{\isacharunderscore}{\kern0pt}dom}\ \isavar{W}\ \isavar{HS}\ \isavar{ent}\ \isavar{Dm}\ \isavar{Eq}\ \isavar{Qf}{\isacharsemicolon}{\kern0pt}\ \isavar{ent}\ \isavar{{\isasymGamma}}\ {\isacharparenleft}{\kern0pt}\isactrlbold {\isasymnot}\isavar{g{\isadigit{1}}{\isachardot}{\kern0pt}{\isadigit{0}}}{\isacharparenright}{\kern0pt}{\isacharsemicolon}{\kern0pt}\ \isavar{ent}\ \isavar{{\isasymGamma}}\ \isavar{g{\isadigit{2}}{\isachardot}{\kern0pt}{\isadigit{0}}}{\isacharsemicolon}{\kern0pt}\ \isavar{W}\ \isavar{g{\isadigit{1}}{\isachardot}{\kern0pt}{\isadigit{0}}}{\isacharsemicolon}{\kern0pt}\ \isavar{W}\ \isavar{g{\isadigit{2}}{\isachardot}{\kern0pt}{\isadigit{0}}}{\isacharsemicolon}{\kern0pt}\ \isavar{W}\ \isavar{M}{\isacharsemicolon}{\kern0pt}\ \isavar{W}\ \isavar{E}{\isasymrbrakk}\ {\isasymLongrightarrow}\ \isaconst{gcalc{\isacharunderscore}{\kern0pt}sig{\isachardot}{\kern0pt}zsx{\isacharunderscore}{\kern0pt}bic}\ \isavar{ent}\ \isavar{{\isasymGamma}}\ {\isacharparenleft}{\kern0pt}\isavar{g{\isadigit{1}}{\isachardot}{\kern0pt}{\isadigit{0}}}\ \isactrlbold {\isasymand}\ \isavar{M}\ \isactrlbold {\isasymor}\ \isavar{g{\isadigit{2}}{\isachardot}{\kern0pt}{\isadigit{0}}}\ \isactrlbold {\isasymand}\ \isavar{E}{\isacharparenright}{\kern0pt}\ \isavar{E}}%
}%
\SNIP{Hybrids-Paper-Statements:context:fo-env+1-0}{%
\isakeywordONE{context}\isamarkupfalse%
\ fo{\isacharunderscore}{\kern0pt}env%
}%
\SNIP{Hybrids-Paper-Statements:thm:fe-Ep-S+1-0}{%
\isakeywordONE{thm}\isamarkupfalse%
\ fe{\isacharunderscore}{\kern0pt}Ep{\isacharunderscore}{\kern0pt}S%
\isanewline%
}%
\SNIP{Hybrids-Paper-Statements:thm:fe-Ep-S+1-1}{%
\isa{{\isasymlbrakk}\isaconst{fo{\isacharunderscore}{\kern0pt}env}\ \isavar{W}\ \isavar{HS}\ \isavar{ent}\ \isavar{Dm}\ \isavar{Eq}\ \isavar{Qf}\ \isavar{Ep}\ \isavar{ehC}\ \isavar{etC}\ \isavar{E{\isadigit{0}}{\isachardot}{\kern0pt}{\isadigit{0}}}\ \isavar{Cn}{\isacharsemicolon}{\kern0pt}\ \isavar{ent}\ \isavar{{\isasymGamma}}\ {\isacharparenleft}{\kern0pt}\isavar{Dm}\ \isavar{x}{\isacharparenright}{\kern0pt}{\isacharsemicolon}{\kern0pt}\ \isavar{ent}\ \isavar{{\isasymGamma}}\ {\isacharparenleft}{\kern0pt}\isavar{Dm}\ \isavar{e}{\isacharparenright}{\kern0pt}{\isasymrbrakk}\ {\isasymLongrightarrow}\ \isavar{ent}\ \isavar{{\isasymGamma}}\ {\isacharparenleft}{\kern0pt}\isavar{Dm}\ {\isacharparenleft}{\kern0pt}\isavar{Ep}\ \isavar{x}\ \isavar{e}{\isacharparenright}{\kern0pt}{\isacharparenright}{\kern0pt}}%
}%
\SNIP{Hybrids-Paper-Statements:thm:fe-prj0-Ep+1-0}{%
\isakeywordONE{thm}\isamarkupfalse%
\ fe{\isacharunderscore}{\kern0pt}prj{\isadigit{0}}{\isacharunderscore}{\kern0pt}Ep%
\isanewline%
}%
\SNIP{Hybrids-Paper-Statements:thm:fe-prj0-Ep+1-1}{%
\isa{{\isasymlbrakk}\isaconst{fo{\isacharunderscore}{\kern0pt}env}\ \isavar{W}\ \isavar{HS}\ \isavar{ent}\ \isavar{Dm}\ \isavar{Eq}\ \isavar{Qf}\ \isavar{Ep}\ \isavar{ehC}\ \isavar{etC}\ \isavar{E{\isadigit{0}}{\isachardot}{\kern0pt}{\isadigit{0}}}\ \isavar{Cn}{\isacharsemicolon}{\kern0pt}\ \isaconst{wfcW}\ \isavar{W}\ \isavar{{\isasymGamma}}{\isacharsemicolon}{\kern0pt}\ \isavar{ent}\ \isavar{{\isasymGamma}}\ {\isacharparenleft}{\kern0pt}\isavar{Dm}\ \isavar{x}{\isacharparenright}{\kern0pt}{\isacharsemicolon}{\kern0pt}\ \isavar{ent}\ \isavar{{\isasymGamma}}\ {\isacharparenleft}{\kern0pt}\isavar{Dm}\ \isavar{e}{\isacharparenright}{\kern0pt}{\isasymrbrakk}\ {\isasymLongrightarrow}\ \isavar{ent}\ \isavar{{\isasymGamma}}\ {\isacharparenleft}{\kern0pt}\isavar{Eq}\ {\isacharparenleft}{\kern0pt}\isaconst{fo{\isacharunderscore}{\kern0pt}env{\isachardot}{\kern0pt}prj}\ \isavar{ehC}\ \isavar{etC}\ \isavar{E{\isadigit{0}}{\isachardot}{\kern0pt}{\isadigit{0}}}\ \isavar{Cn}\ \isactrlbold {\isadigit{0}}\ {\isacharparenleft}{\kern0pt}\isavar{Ep}\ \isavar{x}\ \isavar{e}{\isacharparenright}{\kern0pt}{\isacharparenright}{\kern0pt}\ \isavar{x}{\isacharparenright}{\kern0pt}}%
}%
\SNIP{Hybrids-Paper-Statements:thm:fe-prj-num-Ep+1-0}{%
\isakeywordONE{thm}\isamarkupfalse%
\ fe{\isacharunderscore}{\kern0pt}prj{\isacharunderscore}{\kern0pt}num{\isacharunderscore}{\kern0pt}Ep%
\isanewline%
}%
\SNIP{Hybrids-Paper-Statements:thm:fe-prj-num-Ep+1-1}{%
\isa{{\isasymlbrakk}\isaconst{fo{\isacharunderscore}{\kern0pt}env}\ \isavar{W}\ \isavar{HS}\ \isavar{ent}\ \isavar{Dm}\ \isavar{Eq}\ \isavar{Qf}\ \isavar{Ep}\ \isavar{ehC}\ \isavar{etC}\ \isavar{E{\isadigit{0}}{\isachardot}{\kern0pt}{\isadigit{0}}}\ \isavar{Cn}{\isacharsemicolon}{\kern0pt}\ \isaconst{wfcW}\ \isavar{W}\ \isavar{{\isasymGamma}}{\isacharsemicolon}{\kern0pt}\ \isavar{ent}\ \isavar{{\isasymGamma}}\ {\isacharparenleft}{\kern0pt}\isavar{Dm}\ \isavar{x}{\isacharparenright}{\kern0pt}{\isacharsemicolon}{\kern0pt}\ \isavar{ent}\ \isavar{{\isasymGamma}}\ {\isacharparenleft}{\kern0pt}\isavar{Dm}\ \isavar{e}{\isacharparenright}{\kern0pt}{\isasymrbrakk}\ {\isasymLongrightarrow}\ \isavar{ent}\ \isavar{{\isasymGamma}}\ {\isacharparenleft}{\kern0pt}\isavar{Eq}\ {\isacharparenleft}{\kern0pt}\isaconst{fo{\isacharunderscore}{\kern0pt}env{\isachardot}{\kern0pt}prj}\ \isavar{ehC}\ \isavar{etC}\ \isavar{E{\isadigit{0}}{\isachardot}{\kern0pt}{\isadigit{0}}}\ \isavar{Cn}\ {\isacharparenleft}{\kern0pt}\isactrlbold S\ {\isacharparenleft}{\kern0pt}\isactrlbold n\isavar{n}{\isacharparenright}{\kern0pt}{\isacharparenright}{\kern0pt}\ {\isacharparenleft}{\kern0pt}\isavar{Ep}\ \isavar{x}\ \isavar{e}{\isacharparenright}{\kern0pt}{\isacharparenright}{\kern0pt}\ {\isacharparenleft}{\kern0pt}\isaconst{fo{\isacharunderscore}{\kern0pt}env{\isachardot}{\kern0pt}prj}\ \isavar{ehC}\ \isavar{etC}\ \isavar{E{\isadigit{0}}{\isachardot}{\kern0pt}{\isadigit{0}}}\ \isavar{Cn}\ {\isacharparenleft}{\kern0pt}\isactrlbold n\isavar{n}{\isacharparenright}{\kern0pt}\ \isavar{e}{\isacharparenright}{\kern0pt}{\isacharparenright}{\kern0pt}}%
}%
\SNIP{Hybrids-Paper-Statements:context:fo-env-rec+1-0}{%
\isakeywordONE{context}\isamarkupfalse%
\ fo{\isacharunderscore}{\kern0pt}env{\isacharunderscore}{\kern0pt}rec%
}%
\SNIP{Hybrids-Paper-Statements:thm:fe-prj-S'+1-0}{%
\isakeywordONE{thm}\isamarkupfalse%
\ fe{\isacharunderscore}{\kern0pt}prj{\isacharunderscore}{\kern0pt}S{\isacharprime}{\kern0pt}%
\isanewline%
}%
\SNIP{Hybrids-Paper-Statements:thm:fe-prj-S'+1-1}{%
\isa{{\isasymlbrakk}\isaconst{fo{\isacharunderscore}{\kern0pt}env{\isacharunderscore}{\kern0pt}rec}\ \isavar{W}\ \isavar{HS}\ \isavar{ent}\ \isavar{Dm}\ \isavar{Eq}\ \isavar{Qf}\ \isavar{Ep}\ \isavar{ehC}\ \isavar{etC}\ \isavar{E{\isadigit{0}}{\isachardot}{\kern0pt}{\isadigit{0}}}\ \isavar{Cn}{\isacharsemicolon}{\kern0pt}\ \isaconst{wfcW}\ \isavar{W}\ \isavar{{\isasymGamma}}{\isacharsemicolon}{\kern0pt}\ \isavar{ent}\ \isavar{{\isasymGamma}}\ {\isacharparenleft}{\kern0pt}\isavar{Dm}\ \isavar{e}{\isacharparenright}{\kern0pt}{\isacharsemicolon}{\kern0pt}\ \isavar{ent}\ \isavar{{\isasymGamma}}\ {\isacharparenleft}{\kern0pt}\isavar{i}\ \isactrlbold N{\isacharparenright}{\kern0pt}{\isasymrbrakk}\ {\isasymLongrightarrow}\ \isavar{ent}\ \isavar{{\isasymGamma}}\ {\isacharparenleft}{\kern0pt}\isavar{Dm}\ {\isacharparenleft}{\kern0pt}\isaconst{fo{\isacharunderscore}{\kern0pt}env{\isachardot}{\kern0pt}prj}\ \isavar{ehC}\ \isavar{etC}\ \isavar{E{\isadigit{0}}{\isachardot}{\kern0pt}{\isadigit{0}}}\ \isavar{Cn}\ \isavar{i}\ \isavar{e}{\isacharparenright}{\kern0pt}{\isacharparenright}{\kern0pt}}%
}%
\SNIP{Hybrids-Paper-Statements:context:gcalc+5-0}{%
\isakeywordONE{context}\isamarkupfalse%
\ gcalc%
}%
\SNIP{Hybrids-Paper-Statements:thm:g-via2+1-0}{%
\isakeywordONE{thm}\isamarkupfalse%
\ g{\isacharunderscore}{\kern0pt}via{\isadigit{2}}%
\isanewline%
}%
\SNIP{Hybrids-Paper-Statements:thm:g-via2+1-1}{%
\isa{{\isasymlbrakk}\isaconst{gcalc}\ \isavar{ent}{\isacharsemicolon}{\kern0pt}\ {\isasymAnd}\isabound{{\isasymDelta}}{\isachardot}{\kern0pt}\ {\isasymlbrakk}\isaconst{prf{\isacharunderscore}{\kern0pt}derives{\isachardot}{\kern0pt}entails}\ \isaconst{rga{\isachardot}{\kern0pt}derives}\ \isabound{{\isasymDelta}}\ \isavar{a}{\isacharsemicolon}{\kern0pt}\ \isaconst{prf{\isacharunderscore}{\kern0pt}derives{\isachardot}{\kern0pt}entails}\ \isaconst{rga{\isachardot}{\kern0pt}derives}\ \isabound{{\isasymDelta}}\ \isavar{b}{\isasymrbrakk}\ {\isasymLongrightarrow}\ \isaconst{prf{\isacharunderscore}{\kern0pt}derives{\isachardot}{\kern0pt}entails}\ \isaconst{rga{\isachardot}{\kern0pt}derives}\ \isabound{{\isasymDelta}}\ \isavar{c}{\isacharsemicolon}{\kern0pt}\ \isavar{ent}\ \isavar{{\isasymGamma}}\ \isavar{a}{\isacharsemicolon}{\kern0pt}\ \isavar{ent}\ \isavar{{\isasymGamma}}\ \isavar{b}{\isasymrbrakk}\ {\isasymLongrightarrow}\ \isavar{ent}\ \isavar{{\isasymGamma}}\ \isavar{c}}%
}%
\SNIP{Hybrids-Paper-Statements:thm:gmk-cm-val-fun+1-0}{%
\isakeywordONE{thm}\isamarkupfalse%
\ gmk{\isacharunderscore}{\kern0pt}cm{\isacharunderscore}{\kern0pt}val{\isacharunderscore}{\kern0pt}fun%
\isanewline%
}%
\SNIP{Hybrids-Paper-Statements:thm:gmk-cm-val-fun+1-1}{%
\isa{{\isasymlbrakk}\isaconst{gcalc}\ \isavar{ent}{\isacharsemicolon}{\kern0pt}\ \isavar{ent}\ \isavar{{\isasymGamma}}\ {\isacharparenleft}{\kern0pt}\isavar{c}\ \isactrlbold N{\isacharparenright}{\kern0pt}{\isacharsemicolon}{\kern0pt}\ \isavar{ent}\ \isavar{{\isasymGamma}}\ {\isacharparenleft}{\kern0pt}\isavar{v}\ \isactrlbold N{\isacharparenright}{\kern0pt}{\isacharsemicolon}{\kern0pt}\ \isavar{ent}\ \isavar{{\isasymGamma}}\ {\isacharparenleft}{\kern0pt}\isavar{w}\ \isactrlbold N{\isacharparenright}{\kern0pt}{\isacharsemicolon}{\kern0pt}\ \isavar{ent}\ \isavar{{\isasymGamma}}\ {\isacharparenleft}{\kern0pt}\isaconst{rga{\isachardot}{\kern0pt}cmVal}\ \isavar{c}\ \isavar{v}{\isacharparenright}{\kern0pt}{\isacharsemicolon}{\kern0pt}\ \isavar{ent}\ \isavar{{\isasymGamma}}\ {\isacharparenleft}{\kern0pt}\isaconst{rga{\isachardot}{\kern0pt}cmVal}\ \isavar{c}\ \isavar{w}{\isacharparenright}{\kern0pt}{\isasymrbrakk}\ {\isasymLongrightarrow}\ \isavar{ent}\ \isavar{{\isasymGamma}}\ {\isacharparenleft}{\kern0pt}\isavar{v}\ \isactrlbold {\isacharequal}{\kern0pt}\ \isavar{w}{\isacharparenright}{\kern0pt}}%
}%
\SNIP{Hybrids-Paper-Statements:thm:gmk-cpFst-N+1-0}{%
\isakeywordONE{thm}\isamarkupfalse%
\ gmk{\isacharunderscore}{\kern0pt}cpFst{\isacharunderscore}{\kern0pt}N%
\isanewline%
}%
\SNIP{Hybrids-Paper-Statements:thm:gmk-cpFst-N+1-1}{%
\isa{{\isasymlbrakk}\isaconst{gcalc}\ \isavar{ent}{\isacharsemicolon}{\kern0pt}\ \isavar{ent}\ \isavar{{\isasymGamma}}\ {\isacharparenleft}{\kern0pt}\isavar{c}\ \isactrlbold N{\isacharparenright}{\kern0pt}{\isasymrbrakk}\ {\isasymLongrightarrow}\ \isavar{ent}\ \isavar{{\isasymGamma}}\ {\isacharparenleft}{\kern0pt}\isaconst{rga{\isachardot}{\kern0pt}cpFst}\ \isavar{c}\ \isactrlbold N{\isacharparenright}{\kern0pt}}%
}%
\SNIP{Hybrids-Paper-Statements:thm:gmk-cpSnd-N+1-0}{%
\isakeywordONE{thm}\isamarkupfalse%
\ gmk{\isacharunderscore}{\kern0pt}cpSnd{\isacharunderscore}{\kern0pt}N%
\isanewline%
}%
\SNIP{Hybrids-Paper-Statements:thm:gmk-cpSnd-N+1-1}{%
\isa{{\isasymlbrakk}\isaconst{gcalc}\ \isavar{ent}{\isacharsemicolon}{\kern0pt}\ \isavar{ent}\ \isavar{{\isasymGamma}}\ {\isacharparenleft}{\kern0pt}\isavar{c}\ \isactrlbold N{\isacharparenright}{\kern0pt}{\isasymrbrakk}\ {\isasymLongrightarrow}\ \isavar{ent}\ \isavar{{\isasymGamma}}\ {\isacharparenleft}{\kern0pt}\isaconst{rga{\isachardot}{\kern0pt}cpSnd}\ \isavar{c}\ \isactrlbold N{\isacharparenright}{\kern0pt}}%
}%
\SNIP{Hybrids-Paper-Statements:thm:gpg-ex-A2-read+1-0}{%
\isakeywordONE{thm}\isamarkupfalse%
\ gpg{\isacharunderscore}{\kern0pt}ex{\isacharunderscore}{\kern0pt}A{\isadigit{2}}{\isacharunderscore}{\kern0pt}read%
\isanewline%
}%
\SNIP{Hybrids-Paper-Statements:thm:gpg-ex-A2-read+1-1}{%
\isa{\isaconst{gcalc}\ \isavar{ent}\ {\isasymLongrightarrow}\ \isavar{ent}\ {\isasymemptyset}\ {\isacharparenleft}{\kern0pt}\isaconst{gpgH{\isachardot}{\kern0pt}gmlUFI{\isachardot}{\kern0pt}gml{\isacharunderscore}{\kern0pt}tT}\ {\isacharparenleft}{\kern0pt}\isaconst{gmlPi}\ \isaconst{gpg{\isacharunderscore}{\kern0pt}ex{\isacharunderscore}{\kern0pt}F{\isadigit{2}}}\ {\isacharparenleft}{\kern0pt}\isaconst{gmlFin}\ {\isadigit{2}}{\isacharparenright}{\kern0pt}{\isacharparenright}{\kern0pt}\ \isactrlbold N{\isacharparenright}{\kern0pt}\isasep\isanewline%
}%
\SNIP{Hybrids-Paper-Statements:thm:gpg-ex-A2-read+1-2}{%
\isaconst{gcalc}\ \isavar{ent}\ {\isasymLongrightarrow}\ \isavar{ent}\ {\isasymemptyset}\ {\isacharparenleft}{\kern0pt}\isaconst{rga{\isachardot}{\kern0pt}hfMem}\ {\isacharparenleft}{\kern0pt}\isaconst{gpgH{\isachardot}{\kern0pt}gmlUFI{\isachardot}{\kern0pt}gml{\isacharunderscore}{\kern0pt}tO}\ \isaconst{gpg{\isacharunderscore}{\kern0pt}ex{\isacharunderscore}{\kern0pt}A{\isadigit{2}}}{\isacharparenright}{\kern0pt}\ {\isacharparenleft}{\kern0pt}\isaconst{gpgH{\isachardot}{\kern0pt}gmlUFI{\isachardot}{\kern0pt}gml{\isacharunderscore}{\kern0pt}tT}\ {\isacharparenleft}{\kern0pt}\isaconst{gmlPi}\ \isaconst{gpg{\isacharunderscore}{\kern0pt}ex{\isacharunderscore}{\kern0pt}F{\isadigit{2}}}\ {\isacharparenleft}{\kern0pt}\isaconst{gmlFin}\ {\isadigit{2}}{\isacharparenright}{\kern0pt}{\isacharparenright}{\kern0pt}{\isacharparenright}{\kern0pt}{\isacharparenright}{\kern0pt}}%
}%
\SNIP{Hybrids-Paper-Statements:thm:gpg-fin-interp-hf+1-0}{%
\isakeywordONE{thm}\isamarkupfalse%
\ gpg{\isacharunderscore}{\kern0pt}fin{\isacharunderscore}{\kern0pt}interp{\isacharunderscore}{\kern0pt}hf%
\isanewline%
}%
\SNIP{Hybrids-Paper-Statements:thm:gpg-fin-interp-hf+1-1}{%
\isa{{\isasymlbrakk}\isaconst{gcalc}\ \isavar{ent}{\isacharsemicolon}{\kern0pt}\ \isaconst{gml{\isacharunderscore}{\kern0pt}der{\isacharunderscore}{\kern0pt}fin}\ \isavar{J}{\isasymrbrakk}\ {\isasymLongrightarrow}\ \isaconst{gml{\isacharunderscore}{\kern0pt}rules{\isacharunderscore}{\kern0pt}fin{\isachardot}{\kern0pt}gml{\isacharunderscore}{\kern0pt}holds}\ {\isacharparenleft}{\kern0pt}\isaconst{gml{\isacharunderscore}{\kern0pt}jsig{\isachardot}{\kern0pt}gml{\isacharunderscore}{\kern0pt}Ty}\ \isaconst{trmNat}\ \isaconst{rga{\isachardot}{\kern0pt}hfMem}\ \isaconst{wft}\ \isavar{ent}\ {\isacharparenleft}{\kern0pt}{\isasymlambda}\isabound{{\isasymtau}}\ \isabound{u}\ \isabound{A}{\isachardot}{\kern0pt}\ \isabound{{\isasymtau}}\ {\isasymdownharpoonleft}\ \isaconst{gpgH{\isachardot}{\kern0pt}gmlUFI{\isachardot}{\kern0pt}gml{\isacharunderscore}{\kern0pt}tT}\ \isabound{A}{\isacharparenright}{\kern0pt}\ \isactrlbold {\isadigit{0}}\ {\isacharbraceleft}{\kern0pt}{\isacharbar}{\kern0pt}{\isacharbar}{\kern0pt}{\isacharbraceright}{\kern0pt}{\isacharparenright}{\kern0pt}\ {\isacharparenleft}{\kern0pt}\isaconst{gml{\isacharunderscore}{\kern0pt}jsig{\isachardot}{\kern0pt}gml{\isacharunderscore}{\kern0pt}TyEq}\ \isaconst{trmNat}\ {\isacharparenleft}{\kern0pt}\isactrlbold {\isacharequal}{\kern0pt}{\isacharparenright}{\kern0pt}\ \isaconst{rga{\isachardot}{\kern0pt}hfMem}\ \isaconst{wft}\ \isavar{ent}\ {\isacharparenleft}{\kern0pt}{\isasymlambda}\isabound{{\isasymtau}}\ \isabound{u}\ \isabound{A}{\isachardot}{\kern0pt}\ \isabound{{\isasymtau}}\ {\isasymdownharpoonleft}\ \isaconst{gpgH{\isachardot}{\kern0pt}gmlUFI{\isachardot}{\kern0pt}gml{\isacharunderscore}{\kern0pt}tT}\ \isabound{A}{\isacharparenright}{\kern0pt}\ \isactrlbold {\isadigit{0}}\ {\isacharbraceleft}{\kern0pt}{\isacharbar}{\kern0pt}{\isacharbar}{\kern0pt}{\isacharbraceright}{\kern0pt}{\isacharparenright}{\kern0pt}\ {\isacharparenleft}{\kern0pt}\isaconst{gml{\isacharunderscore}{\kern0pt}jsig{\isachardot}{\kern0pt}gml{\isacharunderscore}{\kern0pt}El}\ \isaconst{trmNat}\ \isaconst{rga{\isachardot}{\kern0pt}hfMem}\ \isaconst{wft}\ \isavar{ent}\ {\isacharparenleft}{\kern0pt}{\isasymlambda}\isabound{{\isasymtau}}\ \isabound{u}\ \isabound{A}{\isachardot}{\kern0pt}\ \isabound{{\isasymtau}}\ {\isasymdownharpoonleft}\ \isaconst{gpgH{\isachardot}{\kern0pt}gmlUFI{\isachardot}{\kern0pt}gml{\isacharunderscore}{\kern0pt}tT}\ \isabound{A}{\isacharparenright}{\kern0pt}\ {\isacharparenleft}{\kern0pt}{\isasymlambda}\isabound{{\isasymtau}}\ \isabound{u}\ \isabound{a}{\isachardot}{\kern0pt}\ \isabound{{\isasymtau}}\ {\isasymdownharpoonleft}\ \isaconst{gpgH{\isachardot}{\kern0pt}gmlUFI{\isachardot}{\kern0pt}gml{\isacharunderscore}{\kern0pt}tO}\ \isabound{a}{\isacharparenright}{\kern0pt}\ \isactrlbold {\isadigit{0}}\ {\isacharbraceleft}{\kern0pt}{\isacharbar}{\kern0pt}{\isacharbar}{\kern0pt}{\isacharbraceright}{\kern0pt}{\isacharparenright}{\kern0pt}\ {\isacharparenleft}{\kern0pt}\isaconst{gml{\isacharunderscore}{\kern0pt}jsig{\isachardot}{\kern0pt}gml{\isacharunderscore}{\kern0pt}ElEq}\ \isaconst{trmNat}\ {\isacharparenleft}{\kern0pt}\isactrlbold {\isacharequal}{\kern0pt}{\isacharparenright}{\kern0pt}\ \isaconst{rga{\isachardot}{\kern0pt}hfMem}\ \isaconst{wft}\ \isavar{ent}\ {\isacharparenleft}{\kern0pt}{\isasymlambda}\isabound{{\isasymtau}}\ \isabound{u}\ \isabound{A}{\isachardot}{\kern0pt}\ \isabound{{\isasymtau}}\ {\isasymdownharpoonleft}\ \isaconst{gpgH{\isachardot}{\kern0pt}gmlUFI{\isachardot}{\kern0pt}gml{\isacharunderscore}{\kern0pt}tT}\ \isabound{A}{\isacharparenright}{\kern0pt}\ {\isacharparenleft}{\kern0pt}{\isasymlambda}\isabound{{\isasymtau}}\ \isabound{u}\ \isabound{a}{\isachardot}{\kern0pt}\ \isabound{{\isasymtau}}\ {\isasymdownharpoonleft}\ \isaconst{gpgH{\isachardot}{\kern0pt}gmlUFI{\isachardot}{\kern0pt}gml{\isacharunderscore}{\kern0pt}tO}\ \isabound{a}{\isacharparenright}{\kern0pt}\ \isactrlbold {\isadigit{0}}\ {\isacharbraceleft}{\kern0pt}{\isacharbar}{\kern0pt}{\isacharbar}{\kern0pt}{\isacharbraceright}{\kern0pt}{\isacharparenright}{\kern0pt}\ {\isacharparenleft}{\kern0pt}\isaconst{gml{\isacharunderscore}{\kern0pt}jsig{\isachardot}{\kern0pt}gml{\isacharunderscore}{\kern0pt}Mor}\ \isaconst{trmNat}\ \isaconst{rga{\isachardot}{\kern0pt}hfMem}\ \isaconst{wft}\ \isavar{ent}\ {\isacharparenleft}{\kern0pt}{\isasymlambda}\isabound{{\isasymtau}}\ \isabound{u}\ \isabound{A}{\isachardot}{\kern0pt}\ \isabound{{\isasymtau}}\ {\isasymdownharpoonleft}\ \isaconst{gpgH{\isachardot}{\kern0pt}gmlUFI{\isachardot}{\kern0pt}gml{\isacharunderscore}{\kern0pt}tT}\ \isabound{A}{\isacharparenright}{\kern0pt}\ {\isacharparenleft}{\kern0pt}{\isasymlambda}\isabound{{\isasymtau}}\ \isabound{u}\ \isabound{a}{\isachardot}{\kern0pt}\ \isabound{{\isasymtau}}\ {\isasymdownharpoonleft}\ \isaconst{gpgH{\isachardot}{\kern0pt}gmlUFI{\isachardot}{\kern0pt}gml{\isacharunderscore}{\kern0pt}tO}\ \isabound{a}{\isacharparenright}{\kern0pt}\ \isactrlbold {\isadigit{0}}\ {\isacharbraceleft}{\kern0pt}{\isacharbar}{\kern0pt}{\isacharbar}{\kern0pt}{\isacharbraceright}{\kern0pt}{\isacharparenright}{\kern0pt}\ \isavar{J}}%
}%
\SNIP{Hybrids-Paper-Statements:thm:hc-body-I+1-0}{%
\isakeywordONE{thm}\isamarkupfalse%
\ hc{\isacharunderscore}{\kern0pt}body{\isacharunderscore}{\kern0pt}I%
\isanewline%
}%
\SNIP{Hybrids-Paper-Statements:thm:hc-body-I+1-1}{%
\isa{{\isasymlbrakk}\isaconst{gcalc}\ \isavar{ent}{\isacharsemicolon}{\kern0pt}\ \isaconst{wfc}\ \isavar{{\isasymGamma}}{\isacharsemicolon}{\kern0pt}\ {\isasymAnd}\isabound{{\isasymDelta}}\ \isabound{n}{\isachardot}{\kern0pt}\ {\isasymlbrakk}\isaconst{wfc}\ \isabound{{\isasymDelta}}{\isacharsemicolon}{\kern0pt}\ {\isasymAnd}\isabound{{\isasymphi}}{\isachardot}{\kern0pt}\ \isavar{ent}\ \isavar{{\isasymGamma}}\ \isabound{{\isasymphi}}\ {\isasymLongrightarrow}\ \isavar{ent}\ \isabound{{\isasymDelta}}\ \isabound{{\isasymphi}}{\isacharsemicolon}{\kern0pt}\ \isavar{ent}\ \isabound{{\isasymDelta}}\ {\isacharparenleft}{\kern0pt}\isabound{n}\ \isactrlbold N{\isacharparenright}{\kern0pt}{\isasymrbrakk}\ {\isasymLongrightarrow}\ \isavar{ent}\ \isabound{{\isasymDelta}}\ {\isacharparenleft}{\kern0pt}\isaconst{case{\isacharunderscore}{\kern0pt}nat}\ \isabound{n}\ {\isacharparenleft}{\kern0pt}\isaconst{rga{\isachardot}{\kern0pt}wtEnvQ}\ \isavar{Q}\ \isavar{x}{\isacharparenright}{\kern0pt}\ {\isasymdownharpoonleft}\ \isaconst{rga{\isachardot}{\kern0pt}hcBb}{\isacharparenright}{\kern0pt}{\isasymrbrakk}\ {\isasymLongrightarrow}\ \isavar{ent}\ \isavar{{\isasymGamma}}\ {\isacharparenleft}{\kern0pt}\isaconst{rga{\isachardot}{\kern0pt}wtEnvQ}\ \isavar{Q}\ \isavar{x}\ {\isasymdownharpoonleft}\ \isaconst{rga{\isachardot}{\kern0pt}hcB}{\isacharparenright}{\kern0pt}}%
}%
\SNIP{Hybrids-Paper-Statements:thm:hc-br-mem-I+1-0}{%
\isakeywordONE{thm}\isamarkupfalse%
\ hc{\isacharunderscore}{\kern0pt}br{\isacharunderscore}{\kern0pt}mem{\isacharunderscore}{\kern0pt}I%
\isanewline%
}%
\SNIP{Hybrids-Paper-Statements:thm:hc-br-mem-I+1-1}{%
\isa{{\isasymlbrakk}\isaconst{gcalc}\ \isavar{ent}{\isacharsemicolon}{\kern0pt}\ \isavar{ent}\ \isavar{{\isasymGamma}}\ {\isacharparenleft}{\kern0pt}\isavar{m}\ \isactrlbold N{\isacharparenright}{\kern0pt}{\isacharsemicolon}{\kern0pt}\ \isavar{ent}\ \isavar{{\isasymGamma}}\ {\isacharparenleft}{\kern0pt}\isaconst{rga{\isachardot}{\kern0pt}hcD}\ \isavar{x}\ \isavar{n}\ \isactrlbold {\isacharequal}{\kern0pt}\ \isactrlbold S\ {\isacharparenleft}{\kern0pt}\isactrlbold S\ \isavar{m}{\isacharparenright}{\kern0pt}{\isacharparenright}{\kern0pt}{\isacharsemicolon}{\kern0pt}\ \isavar{ent}\ \isavar{{\isasymGamma}}\ {\isacharparenleft}{\kern0pt}\isavar{Q}\ \isactrlbold {\isasymcdot}\ \isavar{m}{\isacharparenright}{\kern0pt}{\isasymrbrakk}\ {\isasymLongrightarrow}\ \isavar{ent}\ \isavar{{\isasymGamma}}\ {\isacharparenleft}{\kern0pt}\isaconst{case{\isacharunderscore}{\kern0pt}nat}\ \isavar{n}\ {\isacharparenleft}{\kern0pt}\isaconst{rga{\isachardot}{\kern0pt}wtEnvQ}\ \isavar{Q}\ \isavar{x}{\isacharparenright}{\kern0pt}\ {\isasymdownharpoonleft}\ \isaconst{rga{\isachardot}{\kern0pt}hcBb}{\isacharparenright}{\kern0pt}}%
}%
\SNIP{Hybrids-Paper-Statements:thm:hc-br-skip-I+1-0}{%
\isakeywordONE{thm}\isamarkupfalse%
\ hc{\isacharunderscore}{\kern0pt}br{\isacharunderscore}{\kern0pt}skip{\isacharunderscore}{\kern0pt}I%
\isanewline%
}%
\SNIP{Hybrids-Paper-Statements:thm:hc-br-skip-I+1-1}{%
\isa{{\isasymlbrakk}\isaconst{gcalc}\ \isavar{ent}{\isacharsemicolon}{\kern0pt}\ \isavar{ent}\ \isavar{{\isasymGamma}}\ {\isacharparenleft}{\kern0pt}\isaconst{rga{\isachardot}{\kern0pt}hcD}\ \isavar{x}\ \isavar{n}\ \isactrlbold {\isacharequal}{\kern0pt}\ \isactrlbold S\ \isactrlbold {\isadigit{0}}{\isacharparenright}{\kern0pt}{\isacharsemicolon}{\kern0pt}\ \isaconst{wft}\ \isavar{Q}{\isasymrbrakk}\ {\isasymLongrightarrow}\ \isavar{ent}\ \isavar{{\isasymGamma}}\ {\isacharparenleft}{\kern0pt}\isaconst{case{\isacharunderscore}{\kern0pt}nat}\ \isavar{n}\ {\isacharparenleft}{\kern0pt}\isaconst{rga{\isachardot}{\kern0pt}wtEnvQ}\ \isavar{Q}\ \isavar{x}{\isacharparenright}{\kern0pt}\ {\isasymdownharpoonleft}\ \isaconst{rga{\isachardot}{\kern0pt}hcBb}{\isacharparenright}{\kern0pt}}%
}%
\SNIP{Hybrids-Paper-Statements:thm:hc-empty+1-0}{%
\isakeywordONE{thm}\isamarkupfalse%
\ hc{\isacharunderscore}{\kern0pt}empty%
\isanewline%
}%
\SNIP{Hybrids-Paper-Statements:thm:hc-empty+1-1}{%
\isa{{\isasymlbrakk}\isaconst{gcalc}\ \isavar{ent}{\isacharsemicolon}{\kern0pt}\ \isaconst{wfc}\ \isavar{{\isasymGamma}}{\isasymrbrakk}\ {\isasymLongrightarrow}\ \isavar{ent}\ \isavar{{\isasymGamma}}\ {\isacharparenleft}{\kern0pt}\isaconst{rga{\isachardot}{\kern0pt}trmHC}\ \isactrlbold {\isasymcdot}\ \isaconst{rga{\isachardot}{\kern0pt}hcEmpty}{\isacharparenright}{\kern0pt}}%
}%
\SNIP{Hybrids-Paper-Statements:thm:hc-intro+1-0}{%
\isakeywordONE{thm}\isamarkupfalse%
\ hc{\isacharunderscore}{\kern0pt}intro%
\isanewline%
}%
\SNIP{Hybrids-Paper-Statements:thm:hc-intro+1-1}{%
\isa{{\isasymlbrakk}\isaconst{gcalc}\ \isavar{ent}{\isacharsemicolon}{\kern0pt}\ \isavar{ent}\ \isavar{{\isasymGamma}}\ {\isacharparenleft}{\kern0pt}\isavar{x}\ \isactrlbold N{\isacharparenright}{\kern0pt}{\isacharsemicolon}{\kern0pt}\ \isavar{ent}\ \isavar{{\isasymGamma}}\ {\isacharparenleft}{\kern0pt}\isaconst{wtH{\isachardot}{\kern0pt}wEnv}\ \isavar{x}\ {\isasymdownharpoonleft}\ \isaconst{rga{\isachardot}{\kern0pt}hcB}{\isacharparenright}{\kern0pt}{\isasymrbrakk}\ {\isasymLongrightarrow}\ \isavar{ent}\ \isavar{{\isasymGamma}}\ {\isacharparenleft}{\kern0pt}\isaconst{rga{\isachardot}{\kern0pt}trmHC}\ \isactrlbold {\isasymcdot}\ \isavar{x}{\isacharparenright}{\kern0pt}}%
}%
\SNIP{Hybrids-Paper-Statements:thm:hc-mem-E+1-0}{%
\isakeywordONE{thm}\isamarkupfalse%
\ hc{\isacharunderscore}{\kern0pt}mem{\isacharunderscore}{\kern0pt}E%
\isanewline%
}%
\SNIP{Hybrids-Paper-Statements:thm:hc-mem-E+1-1}{%
\isa{{\isasymlbrakk}\isaconst{gcalc}\ \isavar{ent}{\isacharsemicolon}{\kern0pt}\ \isaconst{wfc}\ \isavar{{\isasymGamma}}{\isacharsemicolon}{\kern0pt}\ \isavar{ent}\ \isavar{{\isasymGamma}}\ {\isacharparenleft}{\kern0pt}\isaconst{rga{\isachardot}{\kern0pt}hcMem}\ \isavar{y}\ \isavar{x}{\isacharparenright}{\kern0pt}{\isacharsemicolon}{\kern0pt}\ \isaconst{wft}\ \isavar{c}{\isacharsemicolon}{\kern0pt}\ {\isasymAnd}\isabound{{\isasymDelta}}\ \isabound{n}{\isachardot}{\kern0pt}\ {\isasymlbrakk}\isaconst{wfc}\ \isabound{{\isasymDelta}}{\isacharsemicolon}{\kern0pt}\ {\isasymAnd}\isabound{{\isasymphi}}{\isachardot}{\kern0pt}\ \isavar{ent}\ \isavar{{\isasymGamma}}\ \isabound{{\isasymphi}}\ {\isasymLongrightarrow}\ \isavar{ent}\ \isabound{{\isasymDelta}}\ \isabound{{\isasymphi}}{\isacharsemicolon}{\kern0pt}\ \isavar{ent}\ \isabound{{\isasymDelta}}\ {\isacharparenleft}{\kern0pt}\isabound{n}\ \isactrlbold N{\isacharparenright}{\kern0pt}{\isacharsemicolon}{\kern0pt}\ \isavar{ent}\ \isabound{{\isasymDelta}}\ {\isacharparenleft}{\kern0pt}\isaconst{rga{\isachardot}{\kern0pt}hcD}\ \isavar{x}\ \isabound{n}\ \isactrlbold {\isacharequal}{\kern0pt}\ \isactrlbold S\ {\isacharparenleft}{\kern0pt}\isactrlbold S\ \isavar{y}{\isacharparenright}{\kern0pt}{\isacharparenright}{\kern0pt}{\isasymrbrakk}\ {\isasymLongrightarrow}\ \isavar{ent}\ \isabound{{\isasymDelta}}\ \isavar{c}{\isasymrbrakk}\ {\isasymLongrightarrow}\ \isavar{ent}\ \isavar{{\isasymGamma}}\ \isavar{c}}%
}%
\SNIP{Hybrids-Paper-Statements:thm:hc-mem-I+1-0}{%
\isakeywordONE{thm}\isamarkupfalse%
\ hc{\isacharunderscore}{\kern0pt}mem{\isacharunderscore}{\kern0pt}I%
\isanewline%
}%
\SNIP{Hybrids-Paper-Statements:thm:hc-mem-I+1-1}{%
\isa{{\isasymlbrakk}\isaconst{gcalc}\ \isavar{ent}{\isacharsemicolon}{\kern0pt}\ \isavar{ent}\ \isavar{{\isasymGamma}}\ {\isacharparenleft}{\kern0pt}\isavar{n}\ \isactrlbold N{\isacharparenright}{\kern0pt}{\isacharsemicolon}{\kern0pt}\ \isavar{ent}\ \isavar{{\isasymGamma}}\ {\isacharparenleft}{\kern0pt}\isaconst{rga{\isachardot}{\kern0pt}hcD}\ \isavar{x}\ \isavar{n}\ \isactrlbold {\isacharequal}{\kern0pt}\ \isactrlbold S\ {\isacharparenleft}{\kern0pt}\isactrlbold S\ \isavar{y}{\isacharparenright}{\kern0pt}{\isacharparenright}{\kern0pt}{\isasymrbrakk}\ {\isasymLongrightarrow}\ \isavar{ent}\ \isavar{{\isasymGamma}}\ {\isacharparenleft}{\kern0pt}\isaconst{rga{\isachardot}{\kern0pt}hcMem}\ \isavar{y}\ \isavar{x}{\isacharparenright}{\kern0pt}}%
}%
\SNIP{Hybrids-Paper-Statements:thm:hc-neq-I+1-0}{%
\isakeywordONE{thm}\isamarkupfalse%
\ hc{\isacharunderscore}{\kern0pt}neq{\isacharunderscore}{\kern0pt}I%
\isanewline%
}%
\SNIP{Hybrids-Paper-Statements:thm:hc-neq-I+1-1}{%
\isa{{\isasymlbrakk}\isaconst{gcalc}\ \isavar{ent}{\isacharsemicolon}{\kern0pt}\ \isaconst{wfc}\ \isavar{{\isasymGamma}}{\isacharsemicolon}{\kern0pt}\ \isavar{ent}\ \isavar{{\isasymGamma}}\ {\isacharparenleft}{\kern0pt}\isavar{a}\ \isactrlbold N{\isacharparenright}{\kern0pt}{\isacharsemicolon}{\kern0pt}\ \isavar{ent}\ \isavar{{\isasymGamma}}\ {\isacharparenleft}{\kern0pt}\isavar{b}\ \isactrlbold N{\isacharparenright}{\kern0pt}{\isacharsemicolon}{\kern0pt}\ {\isasymAnd}\isabound{{\isasymDelta}}{\isachardot}{\kern0pt}\ {\isasymlbrakk}\isaconst{wfc}\ \isabound{{\isasymDelta}}{\isacharsemicolon}{\kern0pt}\ {\isasymAnd}\isabound{{\isasymphi}}{\isachardot}{\kern0pt}\ \isavar{ent}\ \isavar{{\isasymGamma}}\ \isabound{{\isasymphi}}\ {\isasymLongrightarrow}\ \isavar{ent}\ \isabound{{\isasymDelta}}\ \isabound{{\isasymphi}}{\isacharsemicolon}{\kern0pt}\ \isavar{ent}\ \isabound{{\isasymDelta}}\ {\isacharparenleft}{\kern0pt}\isavar{a}\ \isactrlbold {\isacharequal}{\kern0pt}\ \isavar{b}{\isacharparenright}{\kern0pt}{\isasymrbrakk}\ {\isasymLongrightarrow}\ \isavar{ent}\ \isabound{{\isasymDelta}}\ {\isacharparenleft}{\kern0pt}\isactrlbold {\isasymnot}\isavar{a}\ \isactrlbold {\isacharequal}{\kern0pt}\ \isavar{b}{\isacharparenright}{\kern0pt}{\isasymrbrakk}\ {\isasymLongrightarrow}\ \isavar{ent}\ \isavar{{\isasymGamma}}\ {\isacharparenleft}{\kern0pt}\isactrlbold {\isasymnot}\isavar{a}\ \isactrlbold {\isacharequal}{\kern0pt}\ \isavar{b}{\isacharparenright}{\kern0pt}}%
}%
\SNIP{Hybrids-Paper-Statements:thm:hc-skip-clash+1-0}{%
\isakeywordONE{thm}\isamarkupfalse%
\ hc{\isacharunderscore}{\kern0pt}skip{\isacharunderscore}{\kern0pt}clash%
\isanewline%
}%
\SNIP{Hybrids-Paper-Statements:thm:hc-skip-clash+1-1}{%
\isa{{\isasymlbrakk}\isaconst{gcalc}\ \isavar{ent}{\isacharsemicolon}{\kern0pt}\ \isavar{ent}\ \isavar{{\isasymGamma}}\ {\isacharparenleft}{\kern0pt}\isactrlbold S\ \isactrlbold {\isadigit{0}}\ \isactrlbold {\isacharequal}{\kern0pt}\ \isactrlbold S\ {\isacharparenleft}{\kern0pt}\isactrlbold S\ \isavar{y}{\isacharparenright}{\kern0pt}{\isacharparenright}{\kern0pt}{\isacharsemicolon}{\kern0pt}\ \isavar{ent}\ \isavar{{\isasymGamma}}\ {\isacharparenleft}{\kern0pt}\isavar{y}\ \isactrlbold N{\isacharparenright}{\kern0pt}{\isacharsemicolon}{\kern0pt}\ \isaconst{wft}\ \isavar{c}{\isasymrbrakk}\ {\isasymLongrightarrow}\ \isavar{ent}\ \isavar{{\isasymGamma}}\ \isavar{c}}%
}%
\SNIP{Hybrids-Paper-Statements:thm:pgf2-mem-E+1-0}{%
\isakeywordONE{thm}\isamarkupfalse%
\ pgf{\isadigit{2}}{\isacharunderscore}{\kern0pt}mem{\isacharunderscore}{\kern0pt}E%
\isanewline%
}%
\SNIP{Hybrids-Paper-Statements:thm:pgf2-mem-E+1-1}{%
\isa{{\isasymlbrakk}\isaconst{gcalc}\ \isavar{ent}{\isacharsemicolon}{\kern0pt}\ \isaconst{wfc}\ \isavar{{\isasymGamma}}{\isacharsemicolon}{\kern0pt}\ \isavar{ent}\ \isavar{{\isasymGamma}}\ {\isacharparenleft}{\kern0pt}\isaconst{rga{\isachardot}{\kern0pt}hcMem}\ \isaconst{rga{\isachardot}{\kern0pt}hcEmpty}\ {\isacharparenleft}{\kern0pt}\isaconst{rga{\isachardot}{\kern0pt}pgfC{\isadigit{2}}}\ {\isacharparenleft}{\kern0pt}\isactrlbold n\isavar{x}{\isacharparenright}{\kern0pt}{\isacharparenright}{\kern0pt}{\isacharparenright}{\kern0pt}{\isasymrbrakk}\ {\isasymLongrightarrow}\ \isavar{ent}\ \isavar{{\isasymGamma}}\ {\isacharparenleft}{\kern0pt}\isactrlbold {\isasymnot}\isactrlbold A\ \isactrlbold {\isasymcdot}\ \isaconst{rga{\isachardot}{\kern0pt}ofam}\ \isavar{x}{\isacharparenright}{\kern0pt}}%
}%
\SNIP{Hybrids-Paper-Statements:thm:pgf2-mem-I+1-0}{%
\isakeywordONE{thm}\isamarkupfalse%
\ pgf{\isadigit{2}}{\isacharunderscore}{\kern0pt}mem{\isacharunderscore}{\kern0pt}I%
\isanewline%
}%
\SNIP{Hybrids-Paper-Statements:thm:pgf2-mem-I+1-1}{%
\isa{{\isasymlbrakk}\isaconst{gcalc}\ \isavar{ent}{\isacharsemicolon}{\kern0pt}\ \isavar{ent}\ \isavar{{\isasymGamma}}\ {\isacharparenleft}{\kern0pt}\isactrlbold {\isasymnot}\isactrlbold A\ \isactrlbold {\isasymcdot}\ \isaconst{rga{\isachardot}{\kern0pt}ofam}\ \isavar{x}{\isacharparenright}{\kern0pt}{\isasymrbrakk}\ {\isasymLongrightarrow}\ \isavar{ent}\ \isavar{{\isasymGamma}}\ {\isacharparenleft}{\kern0pt}\isaconst{rga{\isachardot}{\kern0pt}hcMem}\ \isaconst{rga{\isachardot}{\kern0pt}hcEmpty}\ {\isacharparenleft}{\kern0pt}\isaconst{rga{\isachardot}{\kern0pt}pgfC{\isadigit{2}}}\ {\isacharparenleft}{\kern0pt}\isactrlbold n\isavar{x}{\isacharparenright}{\kern0pt}{\isacharparenright}{\kern0pt}{\isacharparenright}{\kern0pt}}%
}%
\SNIP{Hybrids-Paper-Statements:thm:pgf2-nmem-E+1-0}{%
\isakeywordONE{thm}\isamarkupfalse%
\ pgf{\isadigit{2}}{\isacharunderscore}{\kern0pt}nmem{\isacharunderscore}{\kern0pt}E%
\isanewline%
}%
\SNIP{Hybrids-Paper-Statements:thm:pgf2-nmem-E+1-1}{%
\isa{{\isasymlbrakk}\isaconst{gcalc}\ \isavar{ent}{\isacharsemicolon}{\kern0pt}\ \isaconst{wfc}\ \isavar{{\isasymGamma}}{\isacharsemicolon}{\kern0pt}\ \isavar{ent}\ \isavar{{\isasymGamma}}\ {\isacharparenleft}{\kern0pt}\isactrlbold {\isasymnot}\isaconst{rga{\isachardot}{\kern0pt}hcMem}\ \isaconst{rga{\isachardot}{\kern0pt}hcEmpty}\ {\isacharparenleft}{\kern0pt}\isaconst{rga{\isachardot}{\kern0pt}pgfC{\isadigit{2}}}\ {\isacharparenleft}{\kern0pt}\isactrlbold n\isavar{x}{\isacharparenright}{\kern0pt}{\isacharparenright}{\kern0pt}{\isacharparenright}{\kern0pt}{\isasymrbrakk}\ {\isasymLongrightarrow}\ \isavar{ent}\ \isavar{{\isasymGamma}}\ {\isacharparenleft}{\kern0pt}\isactrlbold A\ \isactrlbold {\isasymcdot}\ \isaconst{rga{\isachardot}{\kern0pt}ofam}\ \isavar{x}{\isacharparenright}{\kern0pt}}%
}%
\SNIP{Hybrids-Paper-Statements:thm:pgf2-nmem-I+1-0}{%
\isakeywordONE{thm}\isamarkupfalse%
\ pgf{\isadigit{2}}{\isacharunderscore}{\kern0pt}nmem{\isacharunderscore}{\kern0pt}I%
\isanewline%
}%
\SNIP{Hybrids-Paper-Statements:thm:pgf2-nmem-I+1-1}{%
\isa{{\isasymlbrakk}\isaconst{gcalc}\ \isavar{ent}{\isacharsemicolon}{\kern0pt}\ \isaconst{wfc}\ \isavar{{\isasymGamma}}{\isacharsemicolon}{\kern0pt}\ \isavar{ent}\ \isavar{{\isasymGamma}}\ {\isacharparenleft}{\kern0pt}\isactrlbold A\ \isactrlbold {\isasymcdot}\ \isaconst{rga{\isachardot}{\kern0pt}ofam}\ \isavar{x}{\isacharparenright}{\kern0pt}{\isasymrbrakk}\ {\isasymLongrightarrow}\ \isavar{ent}\ \isavar{{\isasymGamma}}\ {\isacharparenleft}{\kern0pt}\isactrlbold {\isasymnot}\isaconst{rga{\isachardot}{\kern0pt}hcMem}\ \isaconst{rga{\isachardot}{\kern0pt}hcEmpty}\ {\isacharparenleft}{\kern0pt}\isaconst{rga{\isachardot}{\kern0pt}pgfC{\isadigit{2}}}\ {\isacharparenleft}{\kern0pt}\isactrlbold n\isavar{x}{\isacharparenright}{\kern0pt}{\isacharparenright}{\kern0pt}{\isacharparenright}{\kern0pt}}%
}%
\SNIP{Hybrids-Paper-Statements:thm:pgf-mem-E+1-0}{%
\isakeywordONE{thm}\isamarkupfalse%
\ pgf{\isacharunderscore}{\kern0pt}mem{\isacharunderscore}{\kern0pt}E%
\isanewline%
}%
\SNIP{Hybrids-Paper-Statements:thm:pgf-mem-E+1-1}{%
\isa{{\isasymlbrakk}\isaconst{gcalc}\ \isavar{ent}{\isacharsemicolon}{\kern0pt}\ \isaconst{wfc}\ \isavar{{\isasymGamma}}{\isacharsemicolon}{\kern0pt}\ \isavar{ent}\ \isavar{{\isasymGamma}}\ {\isacharparenleft}{\kern0pt}\isaconst{rga{\isachardot}{\kern0pt}hcMem}\ \isactrlbold {\isadigit{0}}\ {\isacharparenleft}{\kern0pt}\isaconst{rga{\isachardot}{\kern0pt}pgfC}\ {\isacharparenleft}{\kern0pt}\isactrlbold n\isavar{x}{\isacharparenright}{\kern0pt}{\isacharparenright}{\kern0pt}{\isacharparenright}{\kern0pt}{\isasymrbrakk}\ {\isasymLongrightarrow}\ \isavar{ent}\ \isavar{{\isasymGamma}}\ {\isacharparenleft}{\kern0pt}\isactrlbold {\isasymnot}\isactrlbold A\ \isactrlbold {\isasymcdot}\ \isaconst{rga{\isachardot}{\kern0pt}ofam}\ \isavar{x}{\isacharparenright}{\kern0pt}}%
}%
\SNIP{Hybrids-Paper-Statements:thm:pgf-t-N-g+1-0}{%
\isakeywordONE{thm}\isamarkupfalse%
\ pgf{\isacharunderscore}{\kern0pt}t{\isacharunderscore}{\kern0pt}N{\isacharunderscore}{\kern0pt}g%
\isanewline%
}%
\SNIP{Hybrids-Paper-Statements:thm:pgf-t-N-g+1-1}{%
\isa{{\isasymlbrakk}\isaconst{gcalc}\ \isavar{ent}{\isacharsemicolon}{\kern0pt}\ \isavar{ent}\ \isavar{{\isasymGamma}}\ {\isacharparenleft}{\kern0pt}\isavar{n}\ \isactrlbold N{\isacharparenright}{\kern0pt}{\isasymrbrakk}\ {\isasymLongrightarrow}\ \isavar{ent}\ \isavar{{\isasymGamma}}\ {\isacharparenleft}{\kern0pt}\isaconst{rga{\isachardot}{\kern0pt}cmp}\ \isaconst{sfiApp}\ \isactrlbold {\isasymcdot}\ {\isacharparenleft}{\kern0pt}\isactrlbold n{\isasymlangle}\isavar{x}{\isacharcomma}{\kern0pt}\isavar{x}{\isasymrangle}{\isacharparenright}{\kern0pt}\ \isactrlbold {\isasymcdot}\ \isavar{n}\ \isactrlbold N{\isacharparenright}{\kern0pt}}%
}%
\SNIP{Hybrids-Paper-Statements:thm:g-via0+2-0}{%
\isakeywordONE{thm}\isamarkupfalse%
\ g{\isacharunderscore}{\kern0pt}via{\isadigit{0}}%
\isanewline%
}%
\SNIP{Hybrids-Paper-Statements:thm:g-via0+2-1}{%
\isa{{\isasymlbrakk}\isaconst{gcalc}\ \isavar{ent}{\isacharsemicolon}{\kern0pt}\ {\isasymAnd}\isabound{{\isasymDelta}}{\isachardot}{\kern0pt}\ \isaconst{prf{\isacharunderscore}{\kern0pt}derives{\isachardot}{\kern0pt}entails}\ \isaconst{rga{\isachardot}{\kern0pt}derives}\ \isabound{{\isasymDelta}}\ \isavar{c}{\isasymrbrakk}\ {\isasymLongrightarrow}\ \isavar{ent}\ \isavar{{\isasymGamma}}\ \isavar{c}}%
}%
\SNIP{Hybrids-Paper-Statements:thm:g-wff+2-0}{%
\isakeywordONE{thm}\isamarkupfalse%
\ g{\isacharunderscore}{\kern0pt}wff%
\isanewline%
}%
\SNIP{Hybrids-Paper-Statements:thm:g-wff+2-1}{%
\isa{{\isasymlbrakk}\isaconst{gcalc}\ \isavar{ent}{\isacharsemicolon}{\kern0pt}\ \isavar{ent}\ \isavar{{\isasymGamma}}\ \isavar{c}{\isasymrbrakk}\ {\isasymLongrightarrow}\ \isaconst{wft}\ \isavar{c}}%
}%
\SNIP{Hybrids-Paper-Statements:thm:ir-allE+10-0}{%
\isakeywordONE{thm}\isamarkupfalse%
\ ir{\isacharunderscore}{\kern0pt}allE%
\isanewline%
}%
\SNIP{Hybrids-Paper-Statements:thm:ir-allE+10-1}{%
\isa{{\isasymlbrakk}\isaconst{gcalc}\ \isavar{ent}{\isacharsemicolon}{\kern0pt}\ \isavar{ent}\ \isavar{{\isasymGamma}}\ {\isacharparenleft}{\kern0pt}\isactrlbold A\ \isactrlbold {\isasymcdot}\ \isavar{f}{\isacharparenright}{\kern0pt}{\isacharsemicolon}{\kern0pt}\ \isavar{ent}\ \isavar{{\isasymGamma}}\ {\isacharparenleft}{\kern0pt}\isavar{a}\ \isactrlbold N{\isacharparenright}{\kern0pt}{\isasymrbrakk}\ {\isasymLongrightarrow}\ \isavar{ent}\ \isavar{{\isasymGamma}}\ {\isacharparenleft}{\kern0pt}\isavar{f}\ \isactrlbold {\isasymcdot}\ \isavar{a}{\isacharparenright}{\kern0pt}}%
}%
\SNIP{Hybrids-Paper-Statements:thm:ir-allI+10-0}{%
\isakeywordONE{thm}\isamarkupfalse%
\ ir{\isacharunderscore}{\kern0pt}allI%
\isanewline%
}%
\SNIP{Hybrids-Paper-Statements:thm:ir-allI+10-1}{%
\isa{{\isasymlbrakk}\isaconst{gcalc}\ \isavar{ent}{\isacharsemicolon}{\kern0pt}\ \isavar{ent}\ {\isacharparenleft}{\kern0pt}\isactrlbold v\isactrlsub {\isadigit{0}}\ \isactrlbold N\ {\isasymtriangleright}\ {\isasymupharpoonleft}\isavar{{\isasymGamma}}{\isacharparenright}{\kern0pt}\ {\isacharparenleft}{\kern0pt}{\isacharparenleft}{\kern0pt}{\isasymupharpoonleft}\isavar{f}{\isacharparenright}{\kern0pt}\ \isactrlbold {\isasymcdot}\ \isactrlbold v\isactrlsub {\isadigit{0}}{\isacharparenright}{\kern0pt}{\isasymrbrakk}\ {\isasymLongrightarrow}\ \isavar{ent}\ \isavar{{\isasymGamma}}\ {\isacharparenleft}{\kern0pt}\isactrlbold A\ \isactrlbold {\isasymcdot}\ \isavar{f}{\isacharparenright}{\kern0pt}}%
}%
\SNIP{Hybrids-Paper-Statements:thm:ir-allI-open+7-0}{%
\isakeywordONE{thm}\isamarkupfalse%
\ ir{\isacharunderscore}{\kern0pt}allI{\isacharunderscore}{\kern0pt}open%
\isanewline%
}%
\SNIP{Hybrids-Paper-Statements:thm:ir-allI-open+7-1}{%
\isa{{\isasymlbrakk}\isaconst{gcalc}\ \isavar{ent}{\isacharsemicolon}{\kern0pt}\ \isavar{ent}\ {\isacharparenleft}{\kern0pt}\isactrlbold v\isactrlsub {\isadigit{0}}\ \isactrlbold N\ {\isasymtriangleright}\ {\isasymupharpoonleft}\isavar{{\isasymGamma}}{\isacharparenright}{\kern0pt}\ \isavar{c}{\isasymrbrakk}\ {\isasymLongrightarrow}\ \isavar{ent}\ \isavar{{\isasymGamma}}\ {\isacharparenleft}{\kern0pt}\isactrlbold A\ \isactrlbold {\isasymcdot}\ {\isacharparenleft}{\kern0pt}\isactrlbold {\isasymlambda}\isavar{c}{\isacharparenright}{\kern0pt}{\isacharparenright}{\kern0pt}}%
}%
\SNIP{Hybrids-Paper-Statements:thm:ir-boolI+6-0}{%
\isakeywordONE{thm}\isamarkupfalse%
\ ir{\isacharunderscore}{\kern0pt}boolI%
\isanewline%
}%
\SNIP{Hybrids-Paper-Statements:thm:ir-boolI+6-1}{%
\isa{{\isasymlbrakk}\isaconst{gcalc}\ \isavar{ent}{\isacharsemicolon}{\kern0pt}\ \isavar{ent}\ \isavar{{\isasymGamma}}\ {\isacharparenleft}{\kern0pt}\isavar{a}\ \isactrlbold {\isasymor}\ \isactrlbold {\isasymnot}\isavar{a}{\isacharparenright}{\kern0pt}{\isasymrbrakk}\ {\isasymLongrightarrow}\ \isavar{ent}\ \isavar{{\isasymGamma}}\ {\isacharparenleft}{\kern0pt}\isavar{a}\ \isactrlbold B{\isacharparenright}{\kern0pt}}%
}%
\SNIP{Hybrids-Paper-Statements:thm:ir-conv+7-0}{%
\isakeywordONE{thm}\isamarkupfalse%
\ ir{\isacharunderscore}{\kern0pt}conv%
\isanewline%
}%
\SNIP{Hybrids-Paper-Statements:thm:ir-conv+7-1}{%
\isa{{\isasymlbrakk}\isaconst{gcalc}\ \isavar{ent}{\isacharsemicolon}{\kern0pt}\ \isavar{ent}\ \isavar{{\isasymGamma}}\ \isavar{c{\isacharprime}{\kern0pt}}{\isacharsemicolon}{\kern0pt}\ \isaconst{hstep}\ \isavar{c}\ \isavar{c{\isacharprime}{\kern0pt}}{\isasymrbrakk}\ {\isasymLongrightarrow}\ \isavar{ent}\ \isavar{{\isasymGamma}}\ \isavar{c}}%
}%
\SNIP{Hybrids-Paper-Statements:thm:ir-convE+7-0}{%
\isakeywordONE{thm}\isamarkupfalse%
\ ir{\isacharunderscore}{\kern0pt}convE%
\isanewline%
}%
\SNIP{Hybrids-Paper-Statements:thm:ir-convE+7-1}{%
\isa{{\isasymlbrakk}\isaconst{gcalc}\ \isavar{ent}{\isacharsemicolon}{\kern0pt}\ \isavar{ent}\ \isavar{{\isasymGamma}}\ \isavar{c}{\isacharsemicolon}{\kern0pt}\ \isaconst{hstep}\ \isavar{c}\ \isavar{c{\isacharprime}{\kern0pt}}{\isasymrbrakk}\ {\isasymLongrightarrow}\ \isavar{ent}\ \isavar{{\isasymGamma}}\ \isavar{c{\isacharprime}{\kern0pt}}}%
}%
\SNIP{Hybrids-Paper-Statements:thm:ir-conv-neg+6-0}{%
\isakeywordONE{thm}\isamarkupfalse%
\ ir{\isacharunderscore}{\kern0pt}conv{\isacharunderscore}{\kern0pt}neg%
\isanewline%
}%
\SNIP{Hybrids-Paper-Statements:thm:ir-conv-neg+6-1}{%
\isa{{\isasymlbrakk}\isaconst{gcalc}\ \isavar{ent}{\isacharsemicolon}{\kern0pt}\ \isavar{ent}\ \isavar{{\isasymGamma}}\ {\isacharparenleft}{\kern0pt}\isactrlbold {\isasymnot}\isavar{c{\isacharprime}{\kern0pt}}{\isacharparenright}{\kern0pt}{\isacharsemicolon}{\kern0pt}\ \isaconst{hstep}\ \isavar{c}\ \isavar{c{\isacharprime}{\kern0pt}}{\isasymrbrakk}\ {\isasymLongrightarrow}\ \isavar{ent}\ \isavar{{\isasymGamma}}\ {\isacharparenleft}{\kern0pt}\isactrlbold {\isasymnot}\isavar{c}{\isacharparenright}{\kern0pt}}%
}%
\SNIP{Hybrids-Paper-Statements:thm:ir-conv-negE+6-0}{%
\isakeywordONE{thm}\isamarkupfalse%
\ ir{\isacharunderscore}{\kern0pt}conv{\isacharunderscore}{\kern0pt}negE%
\isanewline%
}%
\SNIP{Hybrids-Paper-Statements:thm:ir-conv-negE+6-1}{%
\isa{{\isasymlbrakk}\isaconst{gcalc}\ \isavar{ent}{\isacharsemicolon}{\kern0pt}\ \isavar{ent}\ \isavar{{\isasymGamma}}\ {\isacharparenleft}{\kern0pt}\isactrlbold {\isasymnot}\isavar{c}{\isacharparenright}{\kern0pt}{\isacharsemicolon}{\kern0pt}\ \isaconst{hstep}\ \isavar{c}\ \isavar{c{\isacharprime}{\kern0pt}}{\isasymrbrakk}\ {\isasymLongrightarrow}\ \isavar{ent}\ \isavar{{\isasymGamma}}\ {\isacharparenleft}{\kern0pt}\isactrlbold {\isasymnot}\isavar{c{\isacharprime}{\kern0pt}}{\isacharparenright}{\kern0pt}}%
}%
\SNIP{Hybrids-Paper-Statements:thm:ir-cut+8-0}{%
\isakeywordONE{thm}\isamarkupfalse%
\ ir{\isacharunderscore}{\kern0pt}cut%
\isanewline%
}%
\SNIP{Hybrids-Paper-Statements:thm:ir-cut+8-1}{%
\isa{{\isasymlbrakk}\isaconst{gcalc}\ \isavar{ent}{\isacharsemicolon}{\kern0pt}\ \isavar{ent}\ \isavar{{\isasymGamma}}\ \isavar{a}{\isacharsemicolon}{\kern0pt}\ \isavar{ent}\ {\isacharparenleft}{\kern0pt}\isavar{a}\ {\isasymtriangleright}\ \isavar{{\isasymGamma}}{\isacharparenright}{\kern0pt}\ \isavar{c}{\isasymrbrakk}\ {\isasymLongrightarrow}\ \isavar{ent}\ \isavar{{\isasymGamma}}\ \isavar{c}}%
}%
\SNIP{Hybrids-Paper-Statements:thm:ir-disjE1+8-0}{%
\isakeywordONE{thm}\isamarkupfalse%
\ ir{\isacharunderscore}{\kern0pt}disjE{\isadigit{1}}%
\isanewline%
}%
\SNIP{Hybrids-Paper-Statements:thm:ir-disjE1+8-1}{%
\isa{{\isasymlbrakk}\isaconst{gcalc}\ \isavar{ent}{\isacharsemicolon}{\kern0pt}\ \isavar{ent}\ \isavar{{\isasymGamma}}\ {\isacharparenleft}{\kern0pt}\isavar{a}\ \isactrlbold {\isasymor}\ \isavar{b}{\isacharparenright}{\kern0pt}{\isacharsemicolon}{\kern0pt}\ \isavar{ent}\ {\isacharparenleft}{\kern0pt}\isavar{a}\ {\isasymtriangleright}\ \isavar{{\isasymGamma}}{\isacharparenright}{\kern0pt}\ \isavar{c}{\isacharsemicolon}{\kern0pt}\ \isavar{ent}\ {\isacharparenleft}{\kern0pt}\isavar{b}\ {\isasymtriangleright}\ \isavar{{\isasymGamma}}{\isacharparenright}{\kern0pt}\ \isavar{c}{\isasymrbrakk}\ {\isasymLongrightarrow}\ \isavar{ent}\ \isavar{{\isasymGamma}}\ \isavar{c}}%
}%
\SNIP{Hybrids-Paper-Statements:thm:ir-disjE2+8-0}{%
\isakeywordONE{thm}\isamarkupfalse%
\ ir{\isacharunderscore}{\kern0pt}disjE{\isadigit{2}}%
\isanewline%
}%
\SNIP{Hybrids-Paper-Statements:thm:ir-disjE2+8-1}{%
\isa{{\isasymlbrakk}\isaconst{gcalc}\ \isavar{ent}{\isacharsemicolon}{\kern0pt}\ \isavar{ent}\ \isavar{{\isasymGamma}}\ {\isacharparenleft}{\kern0pt}\isactrlbold {\isasymnot}{\isacharparenleft}{\kern0pt}\isavar{a}\ \isactrlbold {\isasymor}\ \isavar{b}{\isacharparenright}{\kern0pt}{\isacharparenright}{\kern0pt}{\isasymrbrakk}\ {\isasymLongrightarrow}\ \isavar{ent}\ \isavar{{\isasymGamma}}\ {\isacharparenleft}{\kern0pt}\isactrlbold {\isasymnot}\isavar{a}{\isacharparenright}{\kern0pt}}%
}%
\SNIP{Hybrids-Paper-Statements:thm:ir-disjE3+8-0}{%
\isakeywordONE{thm}\isamarkupfalse%
\ ir{\isacharunderscore}{\kern0pt}disjE{\isadigit{3}}%
\isanewline%
}%
\SNIP{Hybrids-Paper-Statements:thm:ir-disjE3+8-1}{%
\isa{{\isasymlbrakk}\isaconst{gcalc}\ \isavar{ent}{\isacharsemicolon}{\kern0pt}\ \isavar{ent}\ \isavar{{\isasymGamma}}\ {\isacharparenleft}{\kern0pt}\isactrlbold {\isasymnot}{\isacharparenleft}{\kern0pt}\isavar{a}\ \isactrlbold {\isasymor}\ \isavar{b}{\isacharparenright}{\kern0pt}{\isacharparenright}{\kern0pt}{\isasymrbrakk}\ {\isasymLongrightarrow}\ \isavar{ent}\ \isavar{{\isasymGamma}}\ {\isacharparenleft}{\kern0pt}\isactrlbold {\isasymnot}\isavar{b}{\isacharparenright}{\kern0pt}}%
}%
\SNIP{Hybrids-Paper-Statements:thm:ir-disjI1+9-0}{%
\isakeywordONE{thm}\isamarkupfalse%
\ ir{\isacharunderscore}{\kern0pt}disjI{\isadigit{1}}%
\isanewline%
}%
\SNIP{Hybrids-Paper-Statements:thm:ir-disjI1+9-1}{%
\isa{{\isasymlbrakk}\isaconst{gcalc}\ \isavar{ent}{\isacharsemicolon}{\kern0pt}\ \isavar{ent}\ \isavar{{\isasymGamma}}\ \isavar{a}{\isacharsemicolon}{\kern0pt}\ \isaconst{wft}\ \isavar{b}{\isasymrbrakk}\ {\isasymLongrightarrow}\ \isavar{ent}\ \isavar{{\isasymGamma}}\ {\isacharparenleft}{\kern0pt}\isavar{a}\ \isactrlbold {\isasymor}\ \isavar{b}{\isacharparenright}{\kern0pt}}%
}%
\SNIP{Hybrids-Paper-Statements:thm:ir-disjI2+9-0}{%
\isakeywordONE{thm}\isamarkupfalse%
\ ir{\isacharunderscore}{\kern0pt}disjI{\isadigit{2}}%
\isanewline%
}%
\SNIP{Hybrids-Paper-Statements:thm:ir-disjI2+9-1}{%
\isa{{\isasymlbrakk}\isaconst{gcalc}\ \isavar{ent}{\isacharsemicolon}{\kern0pt}\ \isavar{ent}\ \isavar{{\isasymGamma}}\ \isavar{b}{\isacharsemicolon}{\kern0pt}\ \isaconst{wft}\ \isavar{a}{\isasymrbrakk}\ {\isasymLongrightarrow}\ \isavar{ent}\ \isavar{{\isasymGamma}}\ {\isacharparenleft}{\kern0pt}\isavar{a}\ \isactrlbold {\isasymor}\ \isavar{b}{\isacharparenright}{\kern0pt}}%
}%
\SNIP{Hybrids-Paper-Statements:thm:ir-disjI3+8-0}{%
\isakeywordONE{thm}\isamarkupfalse%
\ ir{\isacharunderscore}{\kern0pt}disjI{\isadigit{3}}%
\isanewline%
}%
\SNIP{Hybrids-Paper-Statements:thm:ir-disjI3+8-1}{%
\isa{{\isasymlbrakk}\isaconst{gcalc}\ \isavar{ent}{\isacharsemicolon}{\kern0pt}\ \isavar{ent}\ \isavar{{\isasymGamma}}\ {\isacharparenleft}{\kern0pt}\isactrlbold {\isasymnot}\isavar{a}{\isacharparenright}{\kern0pt}{\isacharsemicolon}{\kern0pt}\ \isavar{ent}\ \isavar{{\isasymGamma}}\ {\isacharparenleft}{\kern0pt}\isactrlbold {\isasymnot}\isavar{b}{\isacharparenright}{\kern0pt}{\isasymrbrakk}\ {\isasymLongrightarrow}\ \isavar{ent}\ \isavar{{\isasymGamma}}\ {\isacharparenleft}{\kern0pt}\isactrlbold {\isasymnot}{\isacharparenleft}{\kern0pt}\isavar{a}\ \isactrlbold {\isasymor}\ \isavar{b}{\isacharparenright}{\kern0pt}{\isacharparenright}{\kern0pt}}%
}%
\SNIP{Hybrids-Paper-Statements:thm:ir-dnegE+8-0}{%
\isakeywordONE{thm}\isamarkupfalse%
\ ir{\isacharunderscore}{\kern0pt}dnegE%
\isanewline%
}%
\SNIP{Hybrids-Paper-Statements:thm:ir-dnegE+8-1}{%
\isa{{\isasymlbrakk}\isaconst{gcalc}\ \isavar{ent}{\isacharsemicolon}{\kern0pt}\ \isavar{ent}\ \isavar{{\isasymGamma}}\ {\isacharparenleft}{\kern0pt}\isactrlbold {\isasymnot}\isactrlbold {\isasymnot}\isavar{a}{\isacharparenright}{\kern0pt}{\isasymrbrakk}\ {\isasymLongrightarrow}\ \isavar{ent}\ \isavar{{\isasymGamma}}\ \isavar{a}}%
}%
\SNIP{Hybrids-Paper-Statements:thm:ir-dnegI+8-0}{%
\isakeywordONE{thm}\isamarkupfalse%
\ ir{\isacharunderscore}{\kern0pt}dnegI%
\isanewline%
}%
\SNIP{Hybrids-Paper-Statements:thm:ir-dnegI+8-1}{%
\isa{{\isasymlbrakk}\isaconst{gcalc}\ \isavar{ent}{\isacharsemicolon}{\kern0pt}\ \isavar{ent}\ \isavar{{\isasymGamma}}\ \isavar{a}{\isasymrbrakk}\ {\isasymLongrightarrow}\ \isavar{ent}\ \isavar{{\isasymGamma}}\ {\isacharparenleft}{\kern0pt}\isactrlbold {\isasymnot}\isactrlbold {\isasymnot}\isavar{a}{\isacharparenright}{\kern0pt}}%
}%
\SNIP{Hybrids-Paper-Statements:thm:ir-eqTI+7-0}{%
\isakeywordONE{thm}\isamarkupfalse%
\ ir{\isacharunderscore}{\kern0pt}eqTI%
\isanewline%
}%
\SNIP{Hybrids-Paper-Statements:thm:ir-eqTI+7-1}{%
\isa{{\isasymlbrakk}\isaconst{gcalc}\ \isavar{ent}{\isacharsemicolon}{\kern0pt}\ \isavar{ent}\ \isavar{{\isasymGamma}}\ {\isacharparenleft}{\kern0pt}\isavar{a}\ \isactrlbold N{\isacharparenright}{\kern0pt}{\isacharsemicolon}{\kern0pt}\ \isavar{ent}\ \isavar{{\isasymGamma}}\ {\isacharparenleft}{\kern0pt}\isavar{b}\ \isactrlbold N{\isacharparenright}{\kern0pt}{\isasymrbrakk}\ {\isasymLongrightarrow}\ \isavar{ent}\ \isavar{{\isasymGamma}}\ {\isacharparenleft}{\kern0pt}\isavar{a}\ \isactrlbold {\isacharequal}{\kern0pt}\ \isavar{b}\ \isactrlbold B{\isacharparenright}{\kern0pt}}%
}%
\SNIP{Hybrids-Paper-Statements:thm:ir-hyp+8-0}{%
\isakeywordONE{thm}\isamarkupfalse%
\ ir{\isacharunderscore}{\kern0pt}hyp%
\isanewline%
}%
\SNIP{Hybrids-Paper-Statements:thm:ir-hyp+8-1}{%
\isa{{\isasymlbrakk}\isaconst{gcalc}\ \isavar{ent}{\isacharsemicolon}{\kern0pt}\ \isaconst{wft}\ \isavar{c}{\isasymrbrakk}\ {\isasymLongrightarrow}\ \isavar{ent}\ {\isacharparenleft}{\kern0pt}\isavar{c}\ {\isasymtriangleright}\ \isavar{{\isasymGamma}}{\isacharparenright}{\kern0pt}\ \isavar{c}}%
}%
\SNIP{Hybrids-Paper-Statements:thm:ir-impI-bool+6-0}{%
\isakeywordONE{thm}\isamarkupfalse%
\ ir{\isacharunderscore}{\kern0pt}impI{\isacharunderscore}{\kern0pt}bool%
\isanewline%
}%
\SNIP{Hybrids-Paper-Statements:thm:ir-impI-bool+6-1}{%
\isa{{\isasymlbrakk}\isaconst{gcalc}\ \isavar{ent}{\isacharsemicolon}{\kern0pt}\ \isavar{ent}\ \isavar{{\isasymGamma}}\ {\isacharparenleft}{\kern0pt}\isavar{a}\ \isactrlbold B{\isacharparenright}{\kern0pt}{\isacharsemicolon}{\kern0pt}\ \isavar{ent}\ {\isacharparenleft}{\kern0pt}\isavar{a}\ {\isasymtriangleright}\ \isavar{{\isasymGamma}}{\isacharparenright}{\kern0pt}\ \isavar{c}{\isasymrbrakk}\ {\isasymLongrightarrow}\ \isavar{ent}\ \isavar{{\isasymGamma}}\ {\isacharparenleft}{\kern0pt}\isavar{a}\ \isactrlbold {\isasymlongrightarrow}\ \isavar{c}{\isacharparenright}{\kern0pt}}%
}%
\SNIP{Hybrids-Paper-Statements:thm:ir-impTI+7-0}{%
\isakeywordONE{thm}\isamarkupfalse%
\ ir{\isacharunderscore}{\kern0pt}impTI%
\isanewline%
}%
\SNIP{Hybrids-Paper-Statements:thm:ir-impTI+7-1}{%
\isa{{\isasymlbrakk}\isaconst{gcalc}\ \isavar{ent}{\isacharsemicolon}{\kern0pt}\ \isavar{ent}\ \isavar{{\isasymGamma}}\ {\isacharparenleft}{\kern0pt}\isavar{a}\ \isactrlbold B{\isacharparenright}{\kern0pt}{\isacharsemicolon}{\kern0pt}\ \isavar{ent}\ \isavar{{\isasymGamma}}\ {\isacharparenleft}{\kern0pt}\isavar{b}\ \isactrlbold B{\isacharparenright}{\kern0pt}{\isasymrbrakk}\ {\isasymLongrightarrow}\ \isavar{ent}\ \isavar{{\isasymGamma}}\ {\isacharparenleft}{\kern0pt}\isavar{a}\ \isactrlbold {\isasymlongrightarrow}\ \isavar{b}\ \isactrlbold B{\isacharparenright}{\kern0pt}}%
}%
\SNIP{Hybrids-Paper-Statements:thm:ir-mp+6-0}{%
\isakeywordONE{thm}\isamarkupfalse%
\ ir{\isacharunderscore}{\kern0pt}mp%
\isanewline%
}%
\SNIP{Hybrids-Paper-Statements:thm:ir-mp+6-1}{%
\isa{{\isasymlbrakk}\isaconst{gcalc}\ \isavar{ent}{\isacharsemicolon}{\kern0pt}\ \isavar{ent}\ \isavar{{\isasymGamma}}\ {\isacharparenleft}{\kern0pt}\isavar{a}\ \isactrlbold {\isasymlongrightarrow}\ \isavar{c}{\isacharparenright}{\kern0pt}{\isacharsemicolon}{\kern0pt}\ \isavar{ent}\ \isavar{{\isasymGamma}}\ \isavar{a}{\isacharsemicolon}{\kern0pt}\ \isaconst{wft}\ \isavar{c}{\isasymrbrakk}\ {\isasymLongrightarrow}\ \isavar{ent}\ \isavar{{\isasymGamma}}\ \isavar{c}}%
}%
\SNIP{Hybrids-Paper-Statements:thm:ir-negE+9-0}{%
\isakeywordONE{thm}\isamarkupfalse%
\ ir{\isacharunderscore}{\kern0pt}negE%
\isanewline%
}%
\SNIP{Hybrids-Paper-Statements:thm:ir-negE+9-1}{%
\isa{{\isasymlbrakk}\isaconst{gcalc}\ \isavar{ent}{\isacharsemicolon}{\kern0pt}\ \isavar{ent}\ \isavar{{\isasymGamma}}\ {\isacharparenleft}{\kern0pt}\isactrlbold {\isasymnot}\isavar{a}{\isacharparenright}{\kern0pt}{\isacharsemicolon}{\kern0pt}\ \isavar{ent}\ \isavar{{\isasymGamma}}\ \isavar{a}{\isacharsemicolon}{\kern0pt}\ \isaconst{wft}\ \isavar{c}{\isasymrbrakk}\ {\isasymLongrightarrow}\ \isavar{ent}\ \isavar{{\isasymGamma}}\ \isavar{c}}%
}%
\SNIP{Hybrids-Paper-Statements:thm:ir-negTI+7-0}{%
\isakeywordONE{thm}\isamarkupfalse%
\ ir{\isacharunderscore}{\kern0pt}negTI%
\isanewline%
}%
\SNIP{Hybrids-Paper-Statements:thm:ir-negTI+7-1}{%
\isa{{\isasymlbrakk}\isaconst{gcalc}\ \isavar{ent}{\isacharsemicolon}{\kern0pt}\ \isavar{ent}\ \isavar{{\isasymGamma}}\ {\isacharparenleft}{\kern0pt}\isavar{a}\ \isactrlbold B{\isacharparenright}{\kern0pt}{\isasymrbrakk}\ {\isasymLongrightarrow}\ \isavar{ent}\ \isavar{{\isasymGamma}}\ {\isacharparenleft}{\kern0pt}\isactrlbold {\isasymnot}\isavar{a}\ \isactrlbold B{\isacharparenright}{\kern0pt}}%
}%
\SNIP{Hybrids-Paper-Statements:thm:ir-not-allE+7-0}{%
\isakeywordONE{thm}\isamarkupfalse%
\ ir{\isacharunderscore}{\kern0pt}not{\isacharunderscore}{\kern0pt}allE%
\isanewline%
}%
\SNIP{Hybrids-Paper-Statements:thm:ir-not-allE+7-1}{%
\isa{{\isasymlbrakk}\isaconst{gcalc}\ \isavar{ent}{\isacharsemicolon}{\kern0pt}\ \isavar{ent}\ \isavar{{\isasymGamma}}\ {\isacharparenleft}{\kern0pt}\isactrlbold {\isasymnot}\isactrlbold A\ \isactrlbold {\isasymcdot}\ \isavar{f}{\isacharparenright}{\kern0pt}{\isacharsemicolon}{\kern0pt}\ \isavar{ent}\ {\isacharparenleft}{\kern0pt}\isactrlbold v\isactrlsub {\isadigit{0}}\ \isactrlbold N\ {\isasymtriangleright}\ \isactrlbold {\isasymnot}{\isacharparenleft}{\kern0pt}{\isasymupharpoonleft}\isavar{f}{\isacharparenright}{\kern0pt}\ \isactrlbold {\isasymcdot}\ \isactrlbold v\isactrlsub {\isadigit{0}}\ {\isasymtriangleright}\ {\isasymupharpoonleft}\isavar{{\isasymGamma}}{\isacharparenright}{\kern0pt}\ {\isacharparenleft}{\kern0pt}{\isasymupharpoonleft}\isavar{c}{\isacharparenright}{\kern0pt}{\isasymrbrakk}\ {\isasymLongrightarrow}\ \isavar{ent}\ \isavar{{\isasymGamma}}\ \isavar{c}}%
}%
\SNIP{Hybrids-Paper-Statements:thm:ir-not-allI+7-0}{%
\isakeywordONE{thm}\isamarkupfalse%
\ ir{\isacharunderscore}{\kern0pt}not{\isacharunderscore}{\kern0pt}allI%
\isanewline%
}%
\SNIP{Hybrids-Paper-Statements:thm:ir-not-allI+7-1}{%
\isa{{\isasymlbrakk}\isaconst{gcalc}\ \isavar{ent}{\isacharsemicolon}{\kern0pt}\ \isavar{ent}\ \isavar{{\isasymGamma}}\ {\isacharparenleft}{\kern0pt}\isactrlbold {\isasymnot}\isavar{f}\ \isactrlbold {\isasymcdot}\ \isavar{a}{\isacharparenright}{\kern0pt}{\isacharsemicolon}{\kern0pt}\ \isavar{ent}\ \isavar{{\isasymGamma}}\ {\isacharparenleft}{\kern0pt}\isavar{a}\ \isactrlbold N{\isacharparenright}{\kern0pt}{\isasymrbrakk}\ {\isasymLongrightarrow}\ \isavar{ent}\ \isavar{{\isasymGamma}}\ {\isacharparenleft}{\kern0pt}\isactrlbold {\isasymnot}\isactrlbold A\ \isactrlbold {\isasymcdot}\ \isavar{f}{\isacharparenright}{\kern0pt}}%
}%
\SNIP{Hybrids-Paper-Statements:thm:ir-orTI+6-0}{%
\isakeywordONE{thm}\isamarkupfalse%
\ ir{\isacharunderscore}{\kern0pt}orTI%
\isanewline%
}%
\SNIP{Hybrids-Paper-Statements:thm:ir-orTI+6-1}{%
\isa{{\isasymlbrakk}\isaconst{gcalc}\ \isavar{ent}{\isacharsemicolon}{\kern0pt}\ \isavar{ent}\ \isavar{{\isasymGamma}}\ {\isacharparenleft}{\kern0pt}\isavar{a}\ \isactrlbold B{\isacharparenright}{\kern0pt}{\isacharsemicolon}{\kern0pt}\ \isavar{ent}\ \isavar{{\isasymGamma}}\ {\isacharparenleft}{\kern0pt}\isavar{b}\ \isactrlbold B{\isacharparenright}{\kern0pt}{\isasymrbrakk}\ {\isasymLongrightarrow}\ \isavar{ent}\ \isavar{{\isasymGamma}}\ {\isacharparenleft}{\kern0pt}\isavar{a}\ \isactrlbold {\isasymor}\ \isavar{b}\ \isactrlbold B{\isacharparenright}{\kern0pt}}%
}%
\SNIP{Hybrids-Paper-Statements:thm:ir-sub1+8-0}{%
\isakeywordONE{thm}\isamarkupfalse%
\ ir{\isacharunderscore}{\kern0pt}sub{\isadigit{1}}%
\isanewline%
}%
\SNIP{Hybrids-Paper-Statements:thm:ir-sub1+8-1}{%
\isa{{\isasymlbrakk}\isaconst{gcalc}\ \isavar{ent}{\isacharsemicolon}{\kern0pt}\ \isavar{ent}\ \isavar{{\isasymGamma}}\ \isavar{c}{\isacharsemicolon}{\kern0pt}\ \isaconst{wfc}\ \isavar{{\isasymGamma}}{\isacharsemicolon}{\kern0pt}\ \isaconst{wft}\ \isavar{s}{\isasymrbrakk}\ {\isasymLongrightarrow}\ \isavar{ent}\ {\isacharparenleft}{\kern0pt}{\isacharbrackleft}{\kern0pt}\isavar{v}{\isasymZpinj}\isavar{s}{\isacharbrackright}{\kern0pt}\isavar{{\isasymGamma}}{\isacharparenright}{\kern0pt}\ {\isacharparenleft}{\kern0pt}{\isacharbrackleft}{\kern0pt}\isavar{v}{\isasymZpinj}\isavar{s}{\isacharbrackright}{\kern0pt}\isavar{c}{\isacharparenright}{\kern0pt}}%
}%
\SNIP{Hybrids-Paper-Statements:thm:ir-subf+8-0}{%
\isakeywordONE{thm}\isamarkupfalse%
\ ir{\isacharunderscore}{\kern0pt}subf%
\isanewline%
}%
\SNIP{Hybrids-Paper-Statements:thm:ir-subf+8-1}{%
\isa{{\isasymlbrakk}\isaconst{gcalc}\ \isavar{ent}{\isacharsemicolon}{\kern0pt}\ \isavar{ent}\ \isavar{{\isasymGamma}}\ \isavar{c}{\isacharsemicolon}{\kern0pt}\ \isaconst{wfc}\ \isavar{{\isasymGamma}}{\isacharsemicolon}{\kern0pt}\ {\isasymAnd}\isabound{v}{\isachardot}{\kern0pt}\ \isaconst{wft}\ {\isacharparenleft}{\kern0pt}\isavar{{\isasymsigma}}\ \isabound{v}{\isacharparenright}{\kern0pt}{\isasymrbrakk}\ {\isasymLongrightarrow}\ \isavar{ent}\ {\isacharparenleft}{\kern0pt}{\isacharparenleft}{\kern0pt}{\isasymdownharpoonleft}{\isacharparenright}{\kern0pt}\ \isavar{{\isasymsigma}}\ {\isacharbar}{\kern0pt}{\isacharbackquote}{\kern0pt}{\isacharbar}{\kern0pt}\ \isavar{{\isasymGamma}}{\isacharparenright}{\kern0pt}\ {\isacharparenleft}{\kern0pt}\isavar{{\isasymsigma}}\ {\isasymdownharpoonleft}\ \isavar{c}{\isacharparenright}{\kern0pt}}%
}%
\SNIP{Hybrids-Paper-Statements:thm:ir-suc-ne0+10-0}{%
\isakeywordONE{thm}\isamarkupfalse%
\ ir{\isacharunderscore}{\kern0pt}suc{\isacharunderscore}{\kern0pt}ne{\isadigit{0}}%
\isanewline%
}%
\SNIP{Hybrids-Paper-Statements:thm:ir-suc-ne0+10-1}{%
\isa{{\isasymlbrakk}\isaconst{gcalc}\ \isavar{ent}{\isacharsemicolon}{\kern0pt}\ \isavar{ent}\ \isavar{{\isasymGamma}}\ {\isacharparenleft}{\kern0pt}\isavar{a}\ \isactrlbold N{\isacharparenright}{\kern0pt}{\isasymrbrakk}\ {\isasymLongrightarrow}\ \isavar{ent}\ \isavar{{\isasymGamma}}\ {\isacharparenleft}{\kern0pt}\isactrlbold S\ \isavar{a}\ \isactrlbold {\isasymnoteq}\ \isactrlbold {\isadigit{0}}{\isacharparenright}{\kern0pt}}%
}%
\SNIP{Hybrids-Paper-Statements:thm:ir-univE+5-0}{%
\isakeywordONE{thm}\isamarkupfalse%
\ ir{\isacharunderscore}{\kern0pt}univE%
\isanewline%
}%
\SNIP{Hybrids-Paper-Statements:thm:ir-univE+5-1}{%
\isa{{\isasymlbrakk}\isaconst{gcalc}\ \isavar{ent}{\isacharsemicolon}{\kern0pt}\ \isavar{ent}\ \isavar{{\isasymGamma}}\ {\isacharparenleft}{\kern0pt}\isactrlbold A\ \isactrlbold {\isasymcdot}\ {\isacharparenleft}{\kern0pt}\isactrlbold {\isasymlambda}\isavar{b}{\isacharparenright}{\kern0pt}{\isacharparenright}{\kern0pt}{\isacharsemicolon}{\kern0pt}\ \isavar{ent}\ \isavar{{\isasymGamma}}\ {\isacharparenleft}{\kern0pt}\isavar{j}\ \isactrlbold N{\isacharparenright}{\kern0pt}{\isasymrbrakk}\ {\isasymLongrightarrow}\ \isavar{ent}\ \isavar{{\isasymGamma}}\ {\isacharparenleft}{\kern0pt}\isaconst{bsub}\ \isavar{j}\ \isavar{b}{\isacharparenright}{\kern0pt}}%
}%
\SNIP{Hybrids-Paper-Statements:thm:ir-weaken0+5-0}{%
\isakeywordONE{thm}\isamarkupfalse%
\ ir{\isacharunderscore}{\kern0pt}weaken{\isadigit{0}}%
\isanewline%
}%
\SNIP{Hybrids-Paper-Statements:thm:ir-weaken0+5-1}{%
\isa{{\isasymlbrakk}\isaconst{gcalc}\ \isavar{ent}{\isacharsemicolon}{\kern0pt}\ \isavar{ent}\ {\isasymemptyset}\ \isavar{c}{\isasymrbrakk}\ {\isasymLongrightarrow}\ \isavar{ent}\ \isavar{{\isasymGamma}}\ \isavar{c}}%
}%
\SNIP{Hybrids-Paper-Statements:thm:ir-weaken-sub+6-0}{%
\isakeywordONE{thm}\isamarkupfalse%
\ ir{\isacharunderscore}{\kern0pt}weaken{\isacharunderscore}{\kern0pt}sub%
\isanewline%
}%
\SNIP{Hybrids-Paper-Statements:thm:ir-weaken-sub+6-1}{%
\isa{{\isasymlbrakk}\isaconst{gcalc}\ \isavar{ent}{\isacharsemicolon}{\kern0pt}\ \isavar{ent}\ \isavar{{\isasymGamma}}\ \isavar{c}{\isacharsemicolon}{\kern0pt}\ \isavar{{\isasymGamma}}\ {\isacharbar}{\kern0pt}{\isasymsubseteq}{\isacharbar}{\kern0pt}\ \isavar{{\isasymDelta}}{\isasymrbrakk}\ {\isasymLongrightarrow}\ \isavar{ent}\ \isavar{{\isasymDelta}}\ \isavar{c}}%
}%
\SNIP{Hybrids-Paper-Statements:thm:rga-embed+2-0}{%
\isakeywordONE{thm}\isamarkupfalse%
\ rga{\isacharunderscore}{\kern0pt}embed%
\isanewline%
}%
\SNIP{Hybrids-Paper-Statements:thm:rga-embed+2-1}{%
\isa{{\isasymlbrakk}\isaconst{gcalc}\ \isavar{ent}{\isacharsemicolon}{\kern0pt}\ \isaconst{prf{\isacharunderscore}{\kern0pt}derives{\isachardot}{\kern0pt}entails}\ \isaconst{rga{\isachardot}{\kern0pt}derives}\ \isavar{H}\ \isavar{c}{\isasymrbrakk}\ {\isasymLongrightarrow}\ \isavar{ent}\ \isavar{H}\ \isavar{c}}%
}%
\SNIP{Hybrids-Paper-Statements:thm:rp-allI+5-0}{%
\isakeywordONE{thm}\isamarkupfalse%
\ rp{\isacharunderscore}{\kern0pt}allI%
\isanewline%
}%
\SNIP{Hybrids-Paper-Statements:thm:rp-allI+5-1}{%
\isa{{\isasymlbrakk}\isaconst{gcalc}\ \isavar{ent}{\isacharsemicolon}{\kern0pt}\ \isaconst{wfc}\ \isavar{{\isasymDelta}}{\isacharsemicolon}{\kern0pt}\ {\isasymAnd}\isabound{j}{\isachardot}{\kern0pt}\ {\isasymnot}\ \isaconst{free}\ \isabound{j}\ \isavar{{\isasymDelta}}\ {\isasymLongrightarrow}\ \isavar{ent}\ {\isacharparenleft}{\kern0pt}\isaconst{trmVar}\ \isabound{j}\ \isactrlbold N\ {\isasymtriangleright}\ \isavar{{\isasymDelta}}{\isacharparenright}{\kern0pt}\ {\isacharparenleft}{\kern0pt}\isaconst{bsub}\ {\isacharparenleft}{\kern0pt}\isaconst{trmVar}\ \isabound{j}{\isacharparenright}{\kern0pt}\ \isavar{b}{\isacharparenright}{\kern0pt}{\isasymrbrakk}\ {\isasymLongrightarrow}\ \isavar{ent}\ \isavar{{\isasymDelta}}\ {\isacharparenleft}{\kern0pt}\isactrlbold A\ \isactrlbold {\isasymcdot}\ {\isacharparenleft}{\kern0pt}\isactrlbold {\isasymlambda}\isavar{b}{\isacharparenright}{\kern0pt}{\isacharparenright}{\kern0pt}}%
}%
\SNIP{Hybrids-Paper-Statements:thm:wpI-all+5-0}{%
\isakeywordONE{thm}\isamarkupfalse%
\ wpI{\isacharunderscore}{\kern0pt}all%
\isanewline%
}%
\SNIP{Hybrids-Paper-Statements:thm:wpI-all+5-1}{%
\isa{{\isasymlbrakk}\isaconst{gcalc}\ \isavar{ent}{\isacharsemicolon}{\kern0pt}\ \isaconst{wfc}\ \isavar{{\isasymGamma}}{\isacharsemicolon}{\kern0pt}\ {\isasymAnd}\isabound{{\isasymDelta}}\ \isabound{j}{\isachardot}{\kern0pt}\ {\isasymlbrakk}\isaconst{wfc}\ \isabound{{\isasymDelta}}{\isacharsemicolon}{\kern0pt}\ {\isasymAnd}\isabound{{\isasymphi}}{\isachardot}{\kern0pt}\ \isavar{ent}\ \isavar{{\isasymGamma}}\ \isabound{{\isasymphi}}\ {\isasymLongrightarrow}\ \isavar{ent}\ \isabound{{\isasymDelta}}\ \isabound{{\isasymphi}}{\isacharsemicolon}{\kern0pt}\ \isavar{ent}\ \isabound{{\isasymDelta}}\ {\isacharparenleft}{\kern0pt}\isabound{j}\ \isactrlbold N{\isacharparenright}{\kern0pt}{\isasymrbrakk}\ {\isasymLongrightarrow}\ \isavar{ent}\ \isabound{{\isasymDelta}}\ {\isacharparenleft}{\kern0pt}\isaconst{bsub}\ \isabound{j}\ \isavar{b}{\isacharparenright}{\kern0pt}{\isasymrbrakk}\ {\isasymLongrightarrow}\ \isavar{ent}\ \isavar{{\isasymGamma}}\ {\isacharparenleft}{\kern0pt}\isactrlbold A\ \isactrlbold {\isasymcdot}\ {\isacharparenleft}{\kern0pt}\isactrlbold {\isasymlambda}\isavar{b}{\isacharparenright}{\kern0pt}{\isacharparenright}{\kern0pt}}%
}%
\SNIP{Hybrids-Paper-Statements:context:gz-adet+1-0}{%
\isakeywordONE{context}\isamarkupfalse%
\ gz{\isacharunderscore}{\kern0pt}adet%
}%
\SNIP{Hybrids-Paper-Statements:thm:ga-SL+1-0}{%
\isakeywordONE{thm}\isamarkupfalse%
\ ga{\isacharunderscore}{\kern0pt}SL%
\isanewline%
}%
\SNIP{Hybrids-Paper-Statements:thm:ga-SL+1-1}{%
\isa{{\isasymlbrakk}\isaconst{gz{\isacharunderscore}{\kern0pt}adet}\ \isavar{mem}\ \isavar{memp}\ \isavar{mpair}\ \isavar{muni}\ \isavar{mpow}\ \isavar{mrep}\ \isavar{msep}\ \isavar{momg}\ \isavar{mch}\ \isavar{gzh}\ \isavar{gzv}\ \isavar{Adm}{\isacharsemicolon}{\kern0pt}\ \isaconst{gz{\isacharunderscore}{\kern0pt}fp{\isachardot}{\kern0pt}okV}\ \isavar{gzv}\ \isavar{{\isasymsigma}}\ \isavar{{\isasymrho}{\isadigit{0}}{\isachardot}{\kern0pt}{\isadigit{0}}}\ \isavar{{\isasymrho}}{\isacharsemicolon}{\kern0pt}\ \isavar{Adm}\ {\isacharparenleft}{\kern0pt}{\isasymlambda}\isabound{{\isasymrho}}\ \isabound{t}\ \isabound{w}{\isachardot}{\kern0pt}\ \isavar{gzh}\ \isabound{{\isasymrho}}\ \isabound{t}\ \isabound{w}\ {\isasymand}\ {\isacharparenleft}{\kern0pt}{\isasymforall}\isabound{{\isasymsigma}}\ \isabound{{\isasymrho}{\isadigit{0}}}{\isachardot}{\kern0pt}\ \isaconst{gz{\isacharunderscore}{\kern0pt}fp{\isachardot}{\kern0pt}okR}\ \isabound{{\isasymsigma}}\ \isabound{{\isasymrho}{\isadigit{0}}}\ \isabound{{\isasymrho}}\ {\isasymlongrightarrow}\ \isavar{gzh}\ \isabound{{\isasymrho}{\isadigit{0}}}\ {\isacharparenleft}{\kern0pt}\isabound{{\isasymsigma}}\ {\isasymdownharpoonleft}\ \isabound{t}{\isacharparenright}{\kern0pt}\ {\isacharparenleft}{\kern0pt}\isaconst{xsubf}\ \isabound{{\isasymsigma}}\ \isabound{w}{\isacharparenright}{\kern0pt}{\isacharparenright}{\kern0pt}{\isacharparenright}{\kern0pt}\ {\isacharparenleft}{\kern0pt}{\isasymlambda}\isabound{{\isasymrho}}\ \isabound{t}\ \isabound{r}{\isachardot}{\kern0pt}\ \isavar{gzv}\ \isabound{{\isasymrho}}\ \isabound{t}\ \isabound{r}\ {\isasymand}\ {\isacharparenleft}{\kern0pt}{\isasymforall}\isabound{{\isasymsigma}}\ \isabound{{\isasymrho}{\isadigit{0}}}{\isachardot}{\kern0pt}\ \isaconst{gz{\isacharunderscore}{\kern0pt}fp{\isachardot}{\kern0pt}okR}\ \isabound{{\isasymsigma}}\ \isabound{{\isasymrho}{\isadigit{0}}}\ \isabound{{\isasymrho}}\ {\isasymlongrightarrow}\ \isavar{gzv}\ \isabound{{\isasymrho}{\isadigit{0}}}\ {\isacharparenleft}{\kern0pt}\isabound{{\isasymsigma}}\ {\isasymdownharpoonleft}\ \isabound{t}{\isacharparenright}{\kern0pt}\ \isabound{r}{\isacharparenright}{\kern0pt}{\isacharparenright}{\kern0pt}{\isacharsemicolon}{\kern0pt}\ \isavar{Adm}\ {\isacharparenleft}{\kern0pt}{\isasymlambda}\isabound{{\isasymrho}}\ \isabound{t}\ \isabound{w}{\isachardot}{\kern0pt}\ \isavar{gzh}\ \isabound{{\isasymrho}}\ \isabound{t}\ \isabound{w}\ {\isasymand}\ {\isacharparenleft}{\kern0pt}{\isasymforall}\isabound{{\isasymsigma}}\ \isabound{{\isasymrho}{\isadigit{0}}}{\isachardot}{\kern0pt}\ \isaconst{gz{\isacharunderscore}{\kern0pt}fp{\isachardot}{\kern0pt}okV}\ \isavar{gzv}\ \isabound{{\isasymsigma}}\ \isabound{{\isasymrho}{\isadigit{0}}}\ \isabound{{\isasymrho}}\ {\isasymlongrightarrow}\ \isavar{gzh}\ \isabound{{\isasymrho}{\isadigit{0}}}\ {\isacharparenleft}{\kern0pt}\isabound{{\isasymsigma}}\ {\isasymdownharpoonleft}\ \isabound{t}{\isacharparenright}{\kern0pt}\ {\isacharparenleft}{\kern0pt}\isaconst{xsubf}\ \isabound{{\isasymsigma}}\ \isabound{w}{\isacharparenright}{\kern0pt}{\isacharparenright}{\kern0pt}{\isacharparenright}{\kern0pt}\ {\isacharparenleft}{\kern0pt}{\isasymlambda}\isabound{{\isasymrho}}\ \isabound{t}\ \isabound{r}{\isachardot}{\kern0pt}\ \isavar{gzv}\ \isabound{{\isasymrho}}\ \isabound{t}\ \isabound{r}\ {\isasymand}\ {\isacharparenleft}{\kern0pt}{\isasymforall}\isabound{{\isasymsigma}}\ \isabound{{\isasymrho}{\isadigit{0}}}{\isachardot}{\kern0pt}\ \isaconst{gz{\isacharunderscore}{\kern0pt}fp{\isachardot}{\kern0pt}okV}\ \isavar{gzv}\ \isabound{{\isasymsigma}}\ \isabound{{\isasymrho}{\isadigit{0}}}\ \isabound{{\isasymrho}}\ {\isasymlongrightarrow}\ \isavar{gzv}\ \isabound{{\isasymrho}{\isadigit{0}}}\ {\isacharparenleft}{\kern0pt}\isabound{{\isasymsigma}}\ {\isasymdownharpoonleft}\ \isabound{t}{\isacharparenright}{\kern0pt}\ \isabound{r}{\isacharparenright}{\kern0pt}{\isacharparenright}{\kern0pt}{\isacharsemicolon}{\kern0pt}\ \isavar{Adm}\ {\isacharparenleft}{\kern0pt}{\isasymlambda}\isabound{{\isasymrho}}\ \isabound{t}\ \isabound{w}{\isachardot}{\kern0pt}\ \isavar{gzh}\ \isabound{{\isasymrho}}\ \isabound{t}\ \isabound{w}\ {\isasymand}\ \isaconst{gz{\isacharunderscore}{\kern0pt}fp{\isachardot}{\kern0pt}slHn}\ \isavar{gzh}\ \isavar{gzv}\ \isabound{{\isasymrho}}\ \isabound{t}\ \isabound{w}{\isacharparenright}{\kern0pt}\ {\isacharparenleft}{\kern0pt}{\isasymlambda}\isabound{{\isasymrho}}\ \isabound{t}\ \isabound{r}{\isachardot}{\kern0pt}\ \isavar{gzv}\ \isabound{{\isasymrho}}\ \isabound{t}\ \isabound{r}\ {\isasymand}\ \isaconst{gz{\isacharunderscore}{\kern0pt}fp{\isachardot}{\kern0pt}slVn}\ \isavar{gzv}\ \isabound{{\isasymrho}}\ \isabound{t}\ \isabound{r}{\isacharparenright}{\kern0pt}{\isasymrbrakk}\ {\isasymLongrightarrow}\ \isavar{gzv}\ \isavar{{\isasymrho}{\isadigit{0}}{\isachardot}{\kern0pt}{\isadigit{0}}}\ {\isacharparenleft}{\kern0pt}\isavar{{\isasymsigma}}\ {\isasymdownharpoonleft}\ \isavar{t}{\isacharparenright}{\kern0pt}\ \isavar{r}\ {\isacharequal}{\kern0pt}\ \isavar{gzv}\ \isavar{{\isasymrho}}\ \isavar{t}\ \isavar{r}}%
}%
\SNIP{Hybrids-Paper-Statements:context:gz-alfp+1-0}{%
\isakeywordONE{context}\isamarkupfalse%
\ gz{\isacharunderscore}{\kern0pt}alfp%
}%
\SNIP{Hybrids-Paper-Statements:thm:ga-det-excl+1-0}{%
\isakeywordONE{thm}\isamarkupfalse%
\ ga{\isacharunderscore}{\kern0pt}det{\isacharunderscore}{\kern0pt}excl%
\isanewline%
}%
\SNIP{Hybrids-Paper-Statements:thm:ga-det-excl+1-1}{%
\isa{{\isasymlbrakk}\isaconst{gz{\isacharunderscore}{\kern0pt}alfp}\ \isavar{mem}\ \isavar{memp}\ \isavar{mpair}\ \isavar{muni}\ \isavar{mpow}\ \isavar{mrep}\ \isavar{msep}\ \isavar{momg}\ \isavar{mch}\ \isavar{gzh}\ \isavar{gzv}\ \isavar{Adm}{\isacharsemicolon}{\kern0pt}\ \isavar{Adm}\ {\isacharparenleft}{\kern0pt}{\isasymlambda}\isabound{{\isasymrho}}\ \isabound{t}\ \isabound{w}{\isachardot}{\kern0pt}\ \isavar{gzh}\ \isabound{{\isasymrho}}\ \isabound{t}\ \isabound{w}\ {\isasymand}\ {\isacharparenleft}{\kern0pt}{\isasymforall}\isabound{w{\isacharprime}{\kern0pt}}{\isachardot}{\kern0pt}\ \isavar{gzh}\ \isabound{{\isasymrho}}\ \isabound{t}\ \isabound{w{\isacharprime}{\kern0pt}}\ {\isasymlongrightarrow}\ \isabound{w{\isacharprime}{\kern0pt}}\ {\isacharequal}{\kern0pt}\ \isabound{w}{\isacharparenright}{\kern0pt}\ {\isasymand}\ {\isacharparenleft}{\kern0pt}{\isasymforall}\isabound{r}{\isachardot}{\kern0pt}\ {\isasymnot}\ \isavar{gzv}\ \isabound{{\isasymrho}}\ \isabound{t}\ \isabound{r}{\isacharparenright}{\kern0pt}{\isacharparenright}{\kern0pt}\ {\isacharparenleft}{\kern0pt}{\isasymlambda}\isabound{{\isasymrho}}\ \isabound{t}\ \isabound{r}{\isachardot}{\kern0pt}\ \isavar{gzv}\ \isabound{{\isasymrho}}\ \isabound{t}\ \isabound{r}\ {\isasymand}\ {\isacharparenleft}{\kern0pt}{\isasymforall}\isabound{r{\isacharprime}{\kern0pt}}{\isachardot}{\kern0pt}\ \isavar{gzv}\ \isabound{{\isasymrho}}\ \isabound{t}\ \isabound{r{\isacharprime}{\kern0pt}}\ {\isasymlongrightarrow}\ \isabound{r{\isacharprime}{\kern0pt}}\ {\isacharequal}{\kern0pt}\ \isabound{r}{\isacharparenright}{\kern0pt}\ {\isasymand}\ {\isacharparenleft}{\kern0pt}{\isasymforall}\isabound{w}{\isachardot}{\kern0pt}\ {\isasymnot}\ \isavar{gzh}\ \isabound{{\isasymrho}}\ \isabound{t}\ \isabound{w}{\isacharparenright}{\kern0pt}{\isacharparenright}{\kern0pt}{\isacharsemicolon}{\kern0pt}\ \isavar{gzh}\ \isavar{{\isasymrho}}\ \isavar{t}\ \isavar{w}{\isasymrbrakk}\ {\isasymLongrightarrow}\ {\isacharparenleft}{\kern0pt}{\isasymforall}\isabound{w{\isacharprime}{\kern0pt}}{\isachardot}{\kern0pt}\ \isavar{gzh}\ \isavar{{\isasymrho}}\ \isavar{t}\ \isabound{w{\isacharprime}{\kern0pt}}\ {\isasymlongrightarrow}\ \isabound{w{\isacharprime}{\kern0pt}}\ {\isacharequal}{\kern0pt}\ \isavar{w}{\isacharparenright}{\kern0pt}\ {\isasymand}\ {\isacharparenleft}{\kern0pt}{\isasymforall}\isabound{r}{\isachardot}{\kern0pt}\ {\isasymnot}\ \isavar{gzv}\ \isavar{{\isasymrho}}\ \isavar{t}\ \isabound{r}{\isacharparenright}{\kern0pt}\isasep\isanewline%
}%
\SNIP{Hybrids-Paper-Statements:thm:ga-det-excl+1-2}{%
{\isasymlbrakk}\isaconst{gz{\isacharunderscore}{\kern0pt}alfp}\ \isavar{mem}\ \isavar{memp}\ \isavar{mpair}\ \isavar{muni}\ \isavar{mpow}\ \isavar{mrep}\ \isavar{msep}\ \isavar{momg}\ \isavar{mch}\ \isavar{gzh}\ \isavar{gzv}\ \isavar{Adm}{\isacharsemicolon}{\kern0pt}\ \isavar{Adm}\ {\isacharparenleft}{\kern0pt}{\isasymlambda}\isabound{{\isasymrho}}\ \isabound{t}\ \isabound{w}{\isachardot}{\kern0pt}\ \isavar{gzh}\ \isabound{{\isasymrho}}\ \isabound{t}\ \isabound{w}\ {\isasymand}\ {\isacharparenleft}{\kern0pt}{\isasymforall}\isabound{w{\isacharprime}{\kern0pt}}{\isachardot}{\kern0pt}\ \isavar{gzh}\ \isabound{{\isasymrho}}\ \isabound{t}\ \isabound{w{\isacharprime}{\kern0pt}}\ {\isasymlongrightarrow}\ \isabound{w{\isacharprime}{\kern0pt}}\ {\isacharequal}{\kern0pt}\ \isabound{w}{\isacharparenright}{\kern0pt}\ {\isasymand}\ {\isacharparenleft}{\kern0pt}{\isasymforall}\isabound{r}{\isachardot}{\kern0pt}\ {\isasymnot}\ \isavar{gzv}\ \isabound{{\isasymrho}}\ \isabound{t}\ \isabound{r}{\isacharparenright}{\kern0pt}{\isacharparenright}{\kern0pt}\ {\isacharparenleft}{\kern0pt}{\isasymlambda}\isabound{{\isasymrho}}\ \isabound{t}\ \isabound{r}{\isachardot}{\kern0pt}\ \isavar{gzv}\ \isabound{{\isasymrho}}\ \isabound{t}\ \isabound{r}\ {\isasymand}\ {\isacharparenleft}{\kern0pt}{\isasymforall}\isabound{r{\isacharprime}{\kern0pt}}{\isachardot}{\kern0pt}\ \isavar{gzv}\ \isabound{{\isasymrho}}\ \isabound{t}\ \isabound{r{\isacharprime}{\kern0pt}}\ {\isasymlongrightarrow}\ \isabound{r{\isacharprime}{\kern0pt}}\ {\isacharequal}{\kern0pt}\ \isabound{r}{\isacharparenright}{\kern0pt}\ {\isasymand}\ {\isacharparenleft}{\kern0pt}{\isasymforall}\isabound{w}{\isachardot}{\kern0pt}\ {\isasymnot}\ \isavar{gzh}\ \isabound{{\isasymrho}}\ \isabound{t}\ \isabound{w}{\isacharparenright}{\kern0pt}{\isacharparenright}{\kern0pt}{\isacharsemicolon}{\kern0pt}\ \isavar{gzv}\ \isavar{{\isasymrho}}\ \isavar{t}\ \isavar{r}{\isasymrbrakk}\ {\isasymLongrightarrow}\ {\isacharparenleft}{\kern0pt}{\isasymforall}\isabound{r{\isacharprime}{\kern0pt}}{\isachardot}{\kern0pt}\ \isavar{gzv}\ \isavar{{\isasymrho}}\ \isavar{t}\ \isabound{r{\isacharprime}{\kern0pt}}\ {\isasymlongrightarrow}\ \isabound{r{\isacharprime}{\kern0pt}}\ {\isacharequal}{\kern0pt}\ \isavar{r}{\isacharparenright}{\kern0pt}\ {\isasymand}\ {\isacharparenleft}{\kern0pt}{\isasymforall}\isabound{w}{\isachardot}{\kern0pt}\ {\isasymnot}\ \isavar{gzh}\ \isavar{{\isasymrho}}\ \isavar{t}\ \isabound{w}{\isacharparenright}{\kern0pt}}%
}%
\SNIP{Hybrids-Paper-Statements:context:gsem+3-0}{%
\isakeywordONE{context}\isamarkupfalse%
\ gsem%
}%
\SNIP{Hybrids-Paper-Statements:thm:gfix-gwosr-ind-par+1-0}{%
\isakeywordONE{thm}\isamarkupfalse%
\ gfix{\isacharunderscore}{\kern0pt}gwosr{\isacharunderscore}{\kern0pt}ind{\isacharunderscore}{\kern0pt}par%
\isanewline%
}%
\SNIP{Hybrids-Paper-Statements:thm:gfix-gwosr-ind-par+1-1}{%
\isa{{\isasymlbrakk}\isaconst{gsem}\ \isavar{S}{\isacharsemicolon}{\kern0pt}\ \isaconst{posP}\ {\isadigit{1}}\ \isavar{{\isasymPhi}}{\isacharsemicolon}{\kern0pt}\ \isaconst{wft}\ \isavar{{\isasymPhi}}{\isacharsemicolon}{\kern0pt}\ \isaconst{wft}\ \isavar{P}{\isacharsemicolon}{\kern0pt}\ {\isasymAnd}\isabound{{\isasymDelta}}\ \isabound{v}{\isachardot}{\kern0pt}\ {\isasymlbrakk}\isaconst{wfc}\ \isabound{{\isasymDelta}}{\isacharsemicolon}{\kern0pt}\ \isaconst{wft}\ \isabound{v}{\isacharsemicolon}{\kern0pt}\ \isaconst{prf{\isacharunderscore}{\kern0pt}derives{\isachardot}{\kern0pt}entails}\ \isavar{S}\ \isabound{{\isasymDelta}}\ {\isacharparenleft}{\kern0pt}\isabound{v}\ \isactrlbold N{\isacharparenright}{\kern0pt}{\isacharsemicolon}{\kern0pt}\ \isaconst{prf{\isacharunderscore}{\kern0pt}derives{\isachardot}{\kern0pt}entails}\ \isavar{S}\ \isabound{{\isasymDelta}}\ {\isacharparenleft}{\kern0pt}\isaconst{trmGfix}\ \isavar{{\isasymPhi}}\ \isactrlbold {\isasymcdot}\ \isabound{v}{\isacharparenright}{\kern0pt}{\isasymrbrakk}\ {\isasymLongrightarrow}\ \isaconst{prf{\isacharunderscore}{\kern0pt}derives{\isachardot}{\kern0pt}entails}\ \isavar{S}\ \isabound{{\isasymDelta}}\ {\isacharparenleft}{\kern0pt}\isavar{P}\ \isactrlbold {\isasymcdot}\ \isabound{v}{\isacharparenright}{\kern0pt}{\isacharsemicolon}{\kern0pt}\ {\isasymAnd}\isabound{{\isasymDelta}}\ \isabound{v}{\isachardot}{\kern0pt}\ {\isasymlbrakk}\isaconst{wfc}\ \isabound{{\isasymDelta}}{\isacharsemicolon}{\kern0pt}\ \isaconst{wft}\ \isabound{v}{\isacharsemicolon}{\kern0pt}\ \isaconst{prf{\isacharunderscore}{\kern0pt}derives{\isachardot}{\kern0pt}entails}\ \isavar{S}\ \isabound{{\isasymDelta}}\ {\isacharparenleft}{\kern0pt}\isabound{v}\ \isactrlbold N{\isacharparenright}{\kern0pt}{\isacharsemicolon}{\kern0pt}\ \isaconst{prf{\isacharunderscore}{\kern0pt}derives{\isachardot}{\kern0pt}entails}\ \isavar{S}\ \isabound{{\isasymDelta}}\ {\isacharparenleft}{\kern0pt}{\isacharparenleft}{\kern0pt}{\isasymupharpoonleft}\isaconst{trmGfix}\ \isavar{{\isasymPhi}}{\isacharparenright}{\kern0pt}\ \isactrlbold {\isasymcdot}\ \isabound{v}{\isacharparenright}{\kern0pt}{\isasymrbrakk}\ {\isasymLongrightarrow}\ \isaconst{prf{\isacharunderscore}{\kern0pt}derives{\isachardot}{\kern0pt}entails}\ \isavar{S}\ \isabound{{\isasymDelta}}\ {\isacharparenleft}{\kern0pt}{\isacharparenleft}{\kern0pt}{\isasymupharpoonleft}\isavar{P}{\isacharparenright}{\kern0pt}\ \isactrlbold {\isasymcdot}\ \isabound{v}{\isacharparenright}{\kern0pt}{\isacharsemicolon}{\kern0pt}\ {\isasymAnd}\isabound{n}{\isachardot}{\kern0pt}\ {\isasymexists}\isabound{s}{\isachardot}{\kern0pt}\ \isaconst{gsem{\isachardot}{\kern0pt}gwosr}\ \isavar{S}\ \isabound{s}\ {\isacharparenleft}{\kern0pt}\isaconst{gsub}\ \isavar{P}\ {\isacharparenleft}{\kern0pt}\isactrlbold n\isabound{n}{\isacharparenright}{\kern0pt}\ \isavar{{\isasymPhi}}{\isacharparenright}{\kern0pt}\ {\isasymlbrace}\isaconst{True}{\isasymrbrace}\ {\isasymLongrightarrow}\ {\isasymexists}\isabound{s}{\isachardot}{\kern0pt}\ \isaconst{gsem{\isachardot}{\kern0pt}gwosr}\ \isavar{S}\ \isabound{s}\ {\isacharparenleft}{\kern0pt}\isavar{P}\ \isactrlbold {\isasymcdot}\ {\isacharparenleft}{\kern0pt}\isactrlbold n\isabound{n}{\isacharparenright}{\kern0pt}{\isacharparenright}{\kern0pt}\ {\isasymlbrace}\isaconst{True}{\isasymrbrace}{\isacharsemicolon}{\kern0pt}\ \isaconst{gsem{\isachardot}{\kern0pt}gwosr}\ \isavar{S}\ \isavar{s}\ {\isacharparenleft}{\kern0pt}\isaconst{trmGfix}\ \isavar{{\isasymPhi}}\ \isactrlbold {\isasymcdot}\ {\isacharparenleft}{\kern0pt}\isactrlbold n\isavar{n}{\isacharparenright}{\kern0pt}{\isacharparenright}{\kern0pt}\ {\isasymlbrace}\isaconst{True}{\isasymrbrace}{\isasymrbrakk}\ {\isasymLongrightarrow}\ {\isasymexists}\isabound{s{\isacharprime}{\kern0pt}}{\isachardot}{\kern0pt}\ \isaconst{gsem{\isachardot}{\kern0pt}gwosr}\ \isavar{S}\ \isabound{s{\isacharprime}{\kern0pt}}\ {\isacharparenleft}{\kern0pt}\isavar{P}\ \isactrlbold {\isasymcdot}\ {\isacharparenleft}{\kern0pt}\isactrlbold n\isavar{n}{\isacharparenright}{\kern0pt}{\isacharparenright}{\kern0pt}\ {\isasymlbrace}\isaconst{True}{\isasymrbrace}}%
}%
\SNIP{Hybrids-Paper-Statements:thm:gs-complete-open+1-0}{%
\isakeywordONE{thm}\isamarkupfalse%
\ gs{\isacharunderscore}{\kern0pt}complete{\isacharunderscore}{\kern0pt}open%
\isanewline%
}%
\SNIP{Hybrids-Paper-Statements:thm:gs-complete-open+1-1}{%
\isa{{\isasymlbrakk}\isaconst{gsem}\ \isavar{S}{\isacharsemicolon}{\kern0pt}\ \isaconst{wft}\ \isavar{c}{\isacharsemicolon}{\kern0pt}\ \isaconst{gsem{\isachardot}{\kern0pt}gwosr}\ \isavar{S}\ \isavar{s}\ \isavar{c}\ {\isasymlbrace}\isaconst{True}{\isasymrbrace}{\isasymrbrakk}\ {\isasymLongrightarrow}\ \isaconst{prf{\isacharunderscore}{\kern0pt}derives{\isachardot}{\kern0pt}entails}\ \isavar{S}\ {\isasymemptyset}\ \isavar{c}}%
}%
\SNIP{Hybrids-Paper-Statements:thm:gwhev-A+1-0}{%
\isakeywordONE{thm}\isamarkupfalse%
\ gwhev{\isacharunderscore}{\kern0pt}A%
\isanewline%
}%
\SNIP{Hybrids-Paper-Statements:thm:gwhev-A+1-1}{%
\isa{\isaconst{gsem}\ \isavar{S}\ {\isasymLongrightarrow}\ \isaconst{gsem{\isachardot}{\kern0pt}gwhev}\ \isavar{S}\ {\isacharparenleft}{\kern0pt}\isaconst{Suc}\ \isavar{s}{\isacharparenright}{\kern0pt}\ \isactrlbold A\ \isaconst{rhA}}%
}%
\SNIP{Hybrids-Paper-Statements:thm:gwhev-gwosr-step-mono+1-0}{%
\isakeywordONE{thm}\isamarkupfalse%
\ gwhev{\isacharunderscore}{\kern0pt}gwosr{\isacharunderscore}{\kern0pt}step{\isacharunderscore}{\kern0pt}mono%
\isanewline%
}%
\SNIP{Hybrids-Paper-Statements:thm:gwhev-gwosr-step-mono+1-1}{%
\isa{{\isasymlbrakk}\isaconst{gsem}\ \isavar{S}{\isacharsemicolon}{\kern0pt}\ \isaconst{gsem}\ \isavar{S{\isadigit{1}}{\isachardot}{\kern0pt}{\isadigit{0}}}{\isacharsemicolon}{\kern0pt}\ {\isasymAnd}\isabound{P}\ \isabound{{\isasymGamma}}\ \isabound{c}{\isachardot}{\kern0pt}\ \isavar{S}\ \isabound{P}\ \isabound{{\isasymGamma}}\ \isabound{c}\ {\isasymLongrightarrow}\ \isavar{S{\isadigit{1}}{\isachardot}{\kern0pt}{\isadigit{0}}}\ \isabound{P}\ \isabound{{\isasymGamma}}\ \isabound{c}{\isacharsemicolon}{\kern0pt}\ \isaconst{gsem{\isachardot}{\kern0pt}gwhev}\ \isavar{S}\ \isavar{s}\ \isavar{t}\ \isavar{w}{\isasymrbrakk}\ {\isasymLongrightarrow}\ \isaconst{gsem{\isachardot}{\kern0pt}gwhev}\ \isavar{S{\isadigit{1}}{\isachardot}{\kern0pt}{\isadigit{0}}}\ \isavar{s}\ \isavar{t}\ \isavar{w}\isasep\isanewline%
}%
\SNIP{Hybrids-Paper-Statements:thm:gwhev-gwosr-step-mono+1-2}{%
{\isasymlbrakk}\isaconst{gsem}\ \isavar{S}{\isacharsemicolon}{\kern0pt}\ \isaconst{gsem}\ \isavar{S{\isadigit{1}}{\isachardot}{\kern0pt}{\isadigit{0}}}{\isacharsemicolon}{\kern0pt}\ {\isasymAnd}\isabound{P}\ \isabound{{\isasymGamma}}\ \isabound{c}{\isachardot}{\kern0pt}\ \isavar{S}\ \isabound{P}\ \isabound{{\isasymGamma}}\ \isabound{c}\ {\isasymLongrightarrow}\ \isavar{S{\isadigit{1}}{\isachardot}{\kern0pt}{\isadigit{0}}}\ \isabound{P}\ \isabound{{\isasymGamma}}\ \isabound{c}{\isacharsemicolon}{\kern0pt}\ \isaconst{gsem{\isachardot}{\kern0pt}gwosr}\ \isavar{S}\ \isavar{s}\ \isavar{t}\ \isavar{r}{\isasymrbrakk}\ {\isasymLongrightarrow}\ \isaconst{gsem{\isachardot}{\kern0pt}gwosr}\ \isavar{S{\isadigit{1}}{\isachardot}{\kern0pt}{\isadigit{0}}}\ \isavar{s}\ \isavar{t}\ \isavar{r}}%
}%
\SNIP{Hybrids-Paper-Statements:thm:gwosr-Aapp-inv+1-0}{%
\isakeywordONE{thm}\isamarkupfalse%
\ gwosr{\isacharunderscore}{\kern0pt}Aapp{\isacharunderscore}{\kern0pt}inv%
\isanewline%
}%
\SNIP{Hybrids-Paper-Statements:thm:gwosr-Aapp-inv+1-1}{%
\isa{{\isasymlbrakk}\isaconst{gsem}\ \isavar{S}{\isacharsemicolon}{\kern0pt}\ \isaconst{gsem{\isachardot}{\kern0pt}gwosr}\ \isavar{S}\ \isavar{s}\ {\isacharparenleft}{\kern0pt}\isactrlbold A\ \isactrlbold {\isasymcdot}\ \isavar{u}{\isacharparenright}{\kern0pt}\ \isavar{r}{\isacharsemicolon}{\kern0pt}\ {\isasymAnd}\isabound{s{\isacharprime}{\kern0pt}}\ \isabound{P}{\isachardot}{\kern0pt}\ {\isasymlbrakk}{\isasymlbrace}\isabound{P}{\isasymrbrace}\ {\isasymle}\ \isabound{s{\isacharprime}{\kern0pt}}{\isacharsemicolon}{\kern0pt}\ \isaconst{prf{\isacharunderscore}{\kern0pt}derives{\isachardot}{\kern0pt}proves}\ \isavar{S}\ \isabound{P}\ {\isacharbraceleft}{\kern0pt}{\isacharbar}{\kern0pt}\isactrlbold v\isactrlsub {\isadigit{0}}\ \isactrlbold N{\isacharbar}{\kern0pt}{\isacharbraceright}{\kern0pt}\ {\isacharparenleft}{\kern0pt}{\isacharparenleft}{\kern0pt}{\isasymupharpoonleft}\isavar{u}{\isacharparenright}{\kern0pt}\ \isactrlbold {\isasymcdot}\ \isactrlbold v\isactrlsub {\isadigit{0}}{\isacharparenright}{\kern0pt}{\isacharsemicolon}{\kern0pt}\ {\isasymforall}\isabound{n}{\isachardot}{\kern0pt}\ {\isasymexists}\isabound{sn}{\isachardot}{\kern0pt}\ \isaconst{gsem{\isachardot}{\kern0pt}gwosr}\ \isavar{S}\ \isabound{sn}\ {\isacharparenleft}{\kern0pt}\isavar{u}\ \isactrlbold {\isasymcdot}\ {\isacharparenleft}{\kern0pt}\isactrlbold n\isabound{n}{\isacharparenright}{\kern0pt}{\isacharparenright}{\kern0pt}\ {\isasymlbrace}\isaconst{True}{\isasymrbrace}{\isacharsemicolon}{\kern0pt}\ \isavar{r}\ {\isacharequal}{\kern0pt}\ {\isasymlbrace}\isaconst{True}{\isasymrbrace}{\isasymrbrakk}\ {\isasymLongrightarrow}\ \isavar{thesis}{\isacharsemicolon}{\kern0pt}\ {\isasymAnd}\isabound{i}\ \isabound{P}\ \isabound{si}{\isachardot}{\kern0pt}\ {\isasymlbrakk}\isaconst{prf{\isacharunderscore}{\kern0pt}derives{\isachardot}{\kern0pt}proves}\ \isavar{S}\ \isabound{P}\ {\isasymemptyset}\ {\isacharparenleft}{\kern0pt}\isactrlbold {\isasymnot}\isavar{u}\ \isactrlbold {\isasymcdot}\ {\isacharparenleft}{\kern0pt}\isactrlbold n\isabound{i}{\isacharparenright}{\kern0pt}{\isacharparenright}{\kern0pt}{\isacharsemicolon}{\kern0pt}\ \isaconst{gsem{\isachardot}{\kern0pt}gwosr}\ \isavar{S}\ \isabound{si}\ {\isacharparenleft}{\kern0pt}\isavar{u}\ \isactrlbold {\isasymcdot}\ {\isacharparenleft}{\kern0pt}\isactrlbold n\isabound{i}{\isacharparenright}{\kern0pt}{\isacharparenright}{\kern0pt}\ {\isasymlbrace}\isaconst{False}{\isasymrbrace}{\isacharsemicolon}{\kern0pt}\ \isavar{r}\ {\isacharequal}{\kern0pt}\ {\isasymlbrace}\isaconst{False}{\isasymrbrace}{\isasymrbrakk}\ {\isasymLongrightarrow}\ \isavar{thesis}{\isasymrbrakk}\ {\isasymLongrightarrow}\ \isavar{thesis}}%
}%
\SNIP{Hybrids-Paper-Statements:thm:gwosr-allT+1-0}{%
\isakeywordONE{thm}\isamarkupfalse%
\ gwosr{\isacharunderscore}{\kern0pt}allT%
\isanewline%
}%
\SNIP{Hybrids-Paper-Statements:thm:gwosr-allT+1-1}{%
\isa{{\isasymlbrakk}\isaconst{gsem}\ \isavar{S}{\isacharsemicolon}{\kern0pt}\ \isaconst{gsem{\isachardot}{\kern0pt}gwhev}\ \isavar{S}\ \isavar{s}\ \isavar{t}\ \isaconst{rhA}{\isacharsemicolon}{\kern0pt}\ {\isasymlbrace}\isavar{P}{\isasymrbrace}\ {\isasymle}\ \isavar{s}{\isacharsemicolon}{\kern0pt}\ \isaconst{prf{\isacharunderscore}{\kern0pt}derives{\isachardot}{\kern0pt}proves}\ \isavar{S}\ \isavar{P}\ {\isacharbraceleft}{\kern0pt}{\isacharbar}{\kern0pt}\isactrlbold v\isactrlsub {\isadigit{0}}\ \isactrlbold N{\isacharbar}{\kern0pt}{\isacharbraceright}{\kern0pt}\ {\isacharparenleft}{\kern0pt}{\isacharparenleft}{\kern0pt}{\isasymupharpoonleft}\isavar{u}{\isacharparenright}{\kern0pt}\ \isactrlbold {\isasymcdot}\ \isactrlbold v\isactrlsub {\isadigit{0}}{\isacharparenright}{\kern0pt}{\isacharsemicolon}{\kern0pt}\ {\isasymforall}\isabound{n}{\isachardot}{\kern0pt}\ {\isasymexists}\isabound{sn}{\isachardot}{\kern0pt}\ \isaconst{gsem{\isachardot}{\kern0pt}gwosr}\ \isavar{S}\ \isabound{sn}\ {\isacharparenleft}{\kern0pt}\isavar{u}\ \isactrlbold {\isasymcdot}\ {\isacharparenleft}{\kern0pt}\isactrlbold n\isabound{n}{\isacharparenright}{\kern0pt}{\isacharparenright}{\kern0pt}\ {\isasymlbrace}\isaconst{True}{\isasymrbrace}{\isasymrbrakk}\ {\isasymLongrightarrow}\ \isaconst{gsem{\isachardot}{\kern0pt}gwosr}\ \isavar{S}\ {\isacharparenleft}{\kern0pt}\isaconst{Suc}\ \isavar{s}{\isacharparenright}{\kern0pt}\ {\isacharparenleft}{\kern0pt}\isavar{t}\ \isactrlbold {\isasymcdot}\ \isavar{u}{\isacharparenright}{\kern0pt}\ {\isasymlbrace}\isaconst{True}{\isasymrbrace}}%
}%
\SNIP{Hybrids-Paper-Statements:thm:gwosr-omv+1-0}{%
\isakeywordONE{thm}\isamarkupfalse%
\ gwosr{\isacharunderscore}{\kern0pt}omv%
\isanewline%
}%
\SNIP{Hybrids-Paper-Statements:thm:gwosr-omv+1-1}{%
\isa{{\isasymlbrakk}\isaconst{gsem}\ \isavar{S}{\isacharsemicolon}{\kern0pt}\ \isaconst{gsem{\isachardot}{\kern0pt}gwosr}\ \isavar{S}\ \isavar{s}\ \isavar{t}\ \isavar{r}{\isasymrbrakk}\ {\isasymLongrightarrow}\ \isaconst{omv}\ \isavar{t}\ \isavar{r}}%
}%
\SNIP{Hybrids-Paper-Statements:context:gcalc-sig+3-0}{%
\isakeywordONE{context}\isamarkupfalse%
\ gcalc{\isacharunderscore}{\kern0pt}sig%
}%
\SNIP{Hybrids-Paper-Statements:thm:gfold-absurd+1-0}{%
\isakeywordONE{thm}\isamarkupfalse%
\ gfold{\isacharunderscore}{\kern0pt}absurd%
\isanewline%
}%
\SNIP{Hybrids-Paper-Statements:thm:gfold-absurd+1-1}{%
\isa{{\isasymlbrakk}\isaconst{gcalc{\isacharunderscore}{\kern0pt}sig}\ \isavar{W}\ \isavar{HS}\ \isavar{ent}{\isacharsemicolon}{\kern0pt}\ \isavar{ent}\ \isavar{{\isasymGamma}}\ {\isacharparenleft}{\kern0pt}\isactrlbold S\ \isactrlbold {\isadigit{0}}\ \isactrlbold {\isacharequal}{\kern0pt}\ \isactrlbold {\isadigit{0}}{\isacharparenright}{\kern0pt}{\isacharsemicolon}{\kern0pt}\ \isavar{W}\ \isavar{c}{\isasymrbrakk}\ {\isasymLongrightarrow}\ \isavar{ent}\ \isavar{{\isasymGamma}}\ \isavar{c}}%
}%
\SNIP{Hybrids-Paper-Statements:thm:gfold-nest-snd+1-0}{%
\isakeywordONE{thm}\isamarkupfalse%
\ gfold{\isacharunderscore}{\kern0pt}nest{\isacharunderscore}{\kern0pt}snd%
\isanewline%
}%
\SNIP{Hybrids-Paper-Statements:thm:gfold-nest-snd+1-1}{%
\isa{{\isasymlbrakk}\isaconst{gcalc{\isacharunderscore}{\kern0pt}sig}\ \isavar{W}\ \isavar{HS}\ \isavar{ent}{\isacharsemicolon}{\kern0pt}\ \isavar{W}\ \isavar{NT}{\isacharsemicolon}{\kern0pt}\ {\isasymAnd}\isabound{E}{\isachardot}{\kern0pt}\ \isabound{E}\ {\isasymin}\ \isaconst{set}\ \isavar{Es}\ {\isasymLongrightarrow}\ {\isasymforall}\isabound{{\isasymDelta}}\ \isabound{k}{\isachardot}{\kern0pt}\ \isaconst{wfcW}\ \isavar{W}\ \isabound{{\isasymDelta}}\ {\isasymlongrightarrow}\ {\isacharparenleft}{\kern0pt}{\isasymforall}\isabound{{\isasymphi}}{\isachardot}{\kern0pt}\ \isavar{ent}\ \isavar{Gk}\ \isabound{{\isasymphi}}\ {\isasymlongrightarrow}\ \isavar{ent}\ \isabound{{\isasymDelta}}\ \isabound{{\isasymphi}}{\isacharparenright}{\kern0pt}\ {\isasymlongrightarrow}\ \isaconst{wft}\ \isabound{k}\ {\isasymlongrightarrow}\ \isavar{ent}\ \isabound{{\isasymDelta}}\ {\isacharparenleft}{\kern0pt}\isabound{k}\ \isactrlbold N{\isacharparenright}{\kern0pt}\ {\isasymlongrightarrow}\ \isavar{ent}\ \isabound{{\isasymDelta}}\ {\isacharparenleft}{\kern0pt}\isaconst{rga{\isachardot}{\kern0pt}cmp}\ \isabound{E}\ \isactrlbold {\isasymcdot}\ \isaconst{rga{\isachardot}{\kern0pt}cpPair}\ {\isacharparenleft}{\kern0pt}\isaconst{rga{\isachardot}{\kern0pt}cpSnd}\ \isabound{k}{\isacharparenright}{\kern0pt}\ {\isacharparenleft}{\kern0pt}\isaconst{rga{\isachardot}{\kern0pt}cpFst}\ {\isacharparenleft}{\kern0pt}\isaconst{rga{\isachardot}{\kern0pt}cpFst}\ \isabound{k}{\isacharparenright}{\kern0pt}{\isacharparenright}{\kern0pt}\ \isactrlbold {\isasymcdot}\ \isaconst{rga{\isachardot}{\kern0pt}cpSnd}\ {\isacharparenleft}{\kern0pt}\isaconst{rga{\isachardot}{\kern0pt}cpFst}\ \isabound{k}{\isacharparenright}{\kern0pt}\ \isactrlbold {\isasymnoteq}\ \isactrlbold {\isadigit{0}}{\isacharparenright}{\kern0pt}\ {\isasymlongrightarrow}\ \isavar{ent}\ \isabound{{\isasymDelta}}\ {\isacharparenleft}{\kern0pt}\isaconst{rga{\isachardot}{\kern0pt}ndAllT}\ \isavar{NT}\ {\isacharparenleft}{\kern0pt}\isaconst{rga{\isachardot}{\kern0pt}cpSnd}\ \isabound{k}{\isacharparenright}{\kern0pt}{\isacharparenright}{\kern0pt}\ {\isasymlongrightarrow}\ \isavar{ent}\ \isabound{{\isasymDelta}}\ {\isacharparenleft}{\kern0pt}\isaconst{rga{\isachardot}{\kern0pt}cmp}\ {\isacharparenleft}{\kern0pt}\isaconst{rga{\isachardot}{\kern0pt}validChkD}\ \isavar{Dt}{\isacharparenright}{\kern0pt}\ \isactrlbold {\isasymcdot}\ {\isacharparenleft}{\kern0pt}\isactrlbold S\ \isabound{k}{\isacharparenright}{\kern0pt}\ \isactrlbold {\isasymcdot}\ {\isacharparenleft}{\kern0pt}\isactrlbold S\ \isabound{k}{\isacharparenright}{\kern0pt}\ \isactrlbold {\isacharequal}{\kern0pt}\ \isactrlbold n\isaconst{Suc}\ {\isadigit{0}}{\isacharparenright}{\kern0pt}\ {\isasymlongrightarrow}\ \isavar{ent}\ \isabound{{\isasymDelta}}\ {\isacharparenleft}{\kern0pt}\isavar{NT}\ \isactrlbold {\isasymcdot}\ \isaconst{rga{\isachardot}{\kern0pt}cpFst}\ \isabound{k}{\isacharparenright}{\kern0pt}{\isasymrbrakk}\ {\isasymLongrightarrow}\ {\isasymforall}\isabound{{\isasymDelta}}\ \isabound{k}{\isachardot}{\kern0pt}\ \isaconst{wfcW}\ \isavar{W}\ \isabound{{\isasymDelta}}\ {\isasymlongrightarrow}\ {\isacharparenleft}{\kern0pt}{\isasymforall}\isabound{{\isasymphi}}{\isachardot}{\kern0pt}\ \isavar{ent}\ \isavar{Gk}\ \isabound{{\isasymphi}}\ {\isasymlongrightarrow}\ \isavar{ent}\ \isabound{{\isasymDelta}}\ \isabound{{\isasymphi}}{\isacharparenright}{\kern0pt}\ {\isasymlongrightarrow}\ \isaconst{wft}\ \isabound{k}\ {\isasymlongrightarrow}\ \isavar{ent}\ \isabound{{\isasymDelta}}\ {\isacharparenleft}{\kern0pt}\isabound{k}\ \isactrlbold N{\isacharparenright}{\kern0pt}\ {\isasymlongrightarrow}\ \isavar{ent}\ \isabound{{\isasymDelta}}\ {\isacharparenleft}{\kern0pt}\isaconst{rga{\isachardot}{\kern0pt}cmp}\ {\isacharparenleft}{\kern0pt}\isaconst{rga{\isachardot}{\kern0pt}orNestIdx}\ \isavar{Es}{\isacharparenright}{\kern0pt}\ \isactrlbold {\isasymcdot}\ \isaconst{rga{\isachardot}{\kern0pt}cpPair}\ {\isacharparenleft}{\kern0pt}\isaconst{rga{\isachardot}{\kern0pt}cpSnd}\ \isabound{k}{\isacharparenright}{\kern0pt}\ {\isacharparenleft}{\kern0pt}\isaconst{rga{\isachardot}{\kern0pt}cpFst}\ {\isacharparenleft}{\kern0pt}\isaconst{rga{\isachardot}{\kern0pt}cpFst}\ \isabound{k}{\isacharparenright}{\kern0pt}{\isacharparenright}{\kern0pt}\ \isactrlbold {\isasymcdot}\ \isaconst{rga{\isachardot}{\kern0pt}cpSnd}\ {\isacharparenleft}{\kern0pt}\isaconst{rga{\isachardot}{\kern0pt}cpFst}\ \isabound{k}{\isacharparenright}{\kern0pt}\ \isactrlbold {\isasymnoteq}\ \isactrlbold {\isadigit{0}}{\isacharparenright}{\kern0pt}\ {\isasymlongrightarrow}\ \isavar{ent}\ \isabound{{\isasymDelta}}\ {\isacharparenleft}{\kern0pt}\isaconst{rga{\isachardot}{\kern0pt}ndAllT}\ \isavar{NT}\ {\isacharparenleft}{\kern0pt}\isaconst{rga{\isachardot}{\kern0pt}cpSnd}\ \isabound{k}{\isacharparenright}{\kern0pt}{\isacharparenright}{\kern0pt}\ {\isasymlongrightarrow}\ \isavar{ent}\ \isabound{{\isasymDelta}}\ {\isacharparenleft}{\kern0pt}\isaconst{rga{\isachardot}{\kern0pt}cmp}\ {\isacharparenleft}{\kern0pt}\isaconst{rga{\isachardot}{\kern0pt}validChkD}\ \isavar{Dt}{\isacharparenright}{\kern0pt}\ \isactrlbold {\isasymcdot}\ {\isacharparenleft}{\kern0pt}\isactrlbold S\ \isabound{k}{\isacharparenright}{\kern0pt}\ \isactrlbold {\isasymcdot}\ {\isacharparenleft}{\kern0pt}\isactrlbold S\ \isabound{k}{\isacharparenright}{\kern0pt}\ \isactrlbold {\isacharequal}{\kern0pt}\ \isactrlbold n\isaconst{Suc}\ {\isadigit{0}}{\isacharparenright}{\kern0pt}\ {\isasymlongrightarrow}\ \isavar{ent}\ \isabound{{\isasymDelta}}\ {\isacharparenleft}{\kern0pt}\isavar{NT}\ \isactrlbold {\isasymcdot}\ \isaconst{rga{\isachardot}{\kern0pt}cpFst}\ \isabound{k}{\isacharparenright}{\kern0pt}}%
}%
\SNIP{Hybrids-Paper-Statements:thm:gfold-snd-and+1-0}{%
\isakeywordONE{thm}\isamarkupfalse%
\ gfold{\isacharunderscore}{\kern0pt}snd{\isacharunderscore}{\kern0pt}and%
\isanewline%
}%
\SNIP{Hybrids-Paper-Statements:thm:gfold-snd-and+1-1}{%
\isa{{\isasymlbrakk}\isaconst{gcalc{\isacharunderscore}{\kern0pt}sig}\ \isavar{W}\ \isavar{HS}\ \isavar{ent}{\isacharsemicolon}{\kern0pt}\ {\isasymforall}\isabound{{\isasymDelta}}\ \isabound{k}{\isachardot}{\kern0pt}\ \isaconst{wfcW}\ \isavar{W}\ \isabound{{\isasymDelta}}\ {\isasymlongrightarrow}\ {\isacharparenleft}{\kern0pt}{\isasymforall}\isabound{{\isasymphi}}{\isachardot}{\kern0pt}\ \isavar{ent}\ \isavar{Gk}\ \isabound{{\isasymphi}}\ {\isasymlongrightarrow}\ \isavar{ent}\ \isabound{{\isasymDelta}}\ \isabound{{\isasymphi}}{\isacharparenright}{\kern0pt}\ {\isasymlongrightarrow}\ \isaconst{wft}\ \isabound{k}\ {\isasymlongrightarrow}\ \isavar{ent}\ \isabound{{\isasymDelta}}\ {\isacharparenleft}{\kern0pt}\isabound{k}\ \isactrlbold N{\isacharparenright}{\kern0pt}\ {\isasymlongrightarrow}\ \isavar{ent}\ \isabound{{\isasymDelta}}\ {\isacharparenleft}{\kern0pt}\isaconst{rga{\isachardot}{\kern0pt}cmp}\ \isavar{E}\ \isactrlbold {\isasymcdot}\ \isaconst{rga{\isachardot}{\kern0pt}cpPair}\ {\isacharparenleft}{\kern0pt}\isaconst{rga{\isachardot}{\kern0pt}cpSnd}\ \isabound{k}{\isacharparenright}{\kern0pt}\ {\isacharparenleft}{\kern0pt}\isaconst{rga{\isachardot}{\kern0pt}cpFst}\ {\isacharparenleft}{\kern0pt}\isaconst{rga{\isachardot}{\kern0pt}cpFst}\ \isabound{k}{\isacharparenright}{\kern0pt}{\isacharparenright}{\kern0pt}\ \isactrlbold {\isasymcdot}\ \isaconst{rga{\isachardot}{\kern0pt}cpSnd}\ {\isacharparenleft}{\kern0pt}\isaconst{rga{\isachardot}{\kern0pt}cpFst}\ \isabound{k}{\isacharparenright}{\kern0pt}\ \isactrlbold {\isasymnoteq}\ \isactrlbold {\isadigit{0}}{\isacharparenright}{\kern0pt}\ {\isasymlongrightarrow}\ \isavar{ent}\ \isabound{{\isasymDelta}}\ {\isacharparenleft}{\kern0pt}\isaconst{rga{\isachardot}{\kern0pt}ndAllT}\ \isavar{NT}\ {\isacharparenleft}{\kern0pt}\isaconst{rga{\isachardot}{\kern0pt}cpSnd}\ \isabound{k}{\isacharparenright}{\kern0pt}{\isacharparenright}{\kern0pt}\ {\isasymlongrightarrow}\ \isavar{ent}\ \isabound{{\isasymDelta}}\ {\isacharparenleft}{\kern0pt}\isaconst{rga{\isachardot}{\kern0pt}cmp}\ {\isacharparenleft}{\kern0pt}\isaconst{rga{\isachardot}{\kern0pt}validChkD}\ \isavar{Dt}{\isacharparenright}{\kern0pt}\ \isactrlbold {\isasymcdot}\ {\isacharparenleft}{\kern0pt}\isactrlbold S\ \isabound{k}{\isacharparenright}{\kern0pt}\ \isactrlbold {\isasymcdot}\ {\isacharparenleft}{\kern0pt}\isactrlbold S\ \isabound{k}{\isacharparenright}{\kern0pt}\ \isactrlbold {\isacharequal}{\kern0pt}\ \isactrlbold n\isaconst{Suc}\ {\isadigit{0}}{\isacharparenright}{\kern0pt}\ {\isasymlongrightarrow}\ \isavar{ent}\ \isabound{{\isasymDelta}}\ {\isacharparenleft}{\kern0pt}\isavar{NT}\ \isactrlbold {\isasymcdot}\ \isaconst{rga{\isachardot}{\kern0pt}cpFst}\ \isabound{k}{\isacharparenright}{\kern0pt}{\isasymrbrakk}\ {\isasymLongrightarrow}\ {\isasymforall}\isabound{{\isasymDelta}}\ \isabound{k}{\isachardot}{\kern0pt}\ \isaconst{wfcW}\ \isavar{W}\ \isabound{{\isasymDelta}}\ {\isasymlongrightarrow}\ {\isacharparenleft}{\kern0pt}{\isasymforall}\isabound{{\isasymphi}}{\isachardot}{\kern0pt}\ \isavar{ent}\ \isavar{Gk}\ \isabound{{\isasymphi}}\ {\isasymlongrightarrow}\ \isavar{ent}\ \isabound{{\isasymDelta}}\ \isabound{{\isasymphi}}{\isacharparenright}{\kern0pt}\ {\isasymlongrightarrow}\ \isaconst{wft}\ \isabound{k}\ {\isasymlongrightarrow}\ \isavar{ent}\ \isabound{{\isasymDelta}}\ {\isacharparenleft}{\kern0pt}\isabound{k}\ \isactrlbold N{\isacharparenright}{\kern0pt}\ {\isasymlongrightarrow}\ \isavar{ent}\ \isabound{{\isasymDelta}}\ {\isacharparenleft}{\kern0pt}\isaconst{rga{\isachardot}{\kern0pt}cmp}\ {\isacharparenleft}{\kern0pt}\isaconst{rga{\isachardot}{\kern0pt}andIdx}\ \isavar{E}\ \isavar{G}{\isacharparenright}{\kern0pt}\ \isactrlbold {\isasymcdot}\ \isaconst{rga{\isachardot}{\kern0pt}cpPair}\ {\isacharparenleft}{\kern0pt}\isaconst{rga{\isachardot}{\kern0pt}cpSnd}\ \isabound{k}{\isacharparenright}{\kern0pt}\ {\isacharparenleft}{\kern0pt}\isaconst{rga{\isachardot}{\kern0pt}cpFst}\ {\isacharparenleft}{\kern0pt}\isaconst{rga{\isachardot}{\kern0pt}cpFst}\ \isabound{k}{\isacharparenright}{\kern0pt}{\isacharparenright}{\kern0pt}\ \isactrlbold {\isasymcdot}\ \isaconst{rga{\isachardot}{\kern0pt}cpSnd}\ {\isacharparenleft}{\kern0pt}\isaconst{rga{\isachardot}{\kern0pt}cpFst}\ \isabound{k}{\isacharparenright}{\kern0pt}\ \isactrlbold {\isasymnoteq}\ \isactrlbold {\isadigit{0}}{\isacharparenright}{\kern0pt}\ {\isasymlongrightarrow}\ \isavar{ent}\ \isabound{{\isasymDelta}}\ {\isacharparenleft}{\kern0pt}\isaconst{rga{\isachardot}{\kern0pt}ndAllT}\ \isavar{NT}\ {\isacharparenleft}{\kern0pt}\isaconst{rga{\isachardot}{\kern0pt}cpSnd}\ \isabound{k}{\isacharparenright}{\kern0pt}{\isacharparenright}{\kern0pt}\ {\isasymlongrightarrow}\ \isavar{ent}\ \isabound{{\isasymDelta}}\ {\isacharparenleft}{\kern0pt}\isaconst{rga{\isachardot}{\kern0pt}cmp}\ {\isacharparenleft}{\kern0pt}\isaconst{rga{\isachardot}{\kern0pt}validChkD}\ \isavar{Dt}{\isacharparenright}{\kern0pt}\ \isactrlbold {\isasymcdot}\ {\isacharparenleft}{\kern0pt}\isactrlbold S\ \isabound{k}{\isacharparenright}{\kern0pt}\ \isactrlbold {\isasymcdot}\ {\isacharparenleft}{\kern0pt}\isactrlbold S\ \isabound{k}{\isacharparenright}{\kern0pt}\ \isactrlbold {\isacharequal}{\kern0pt}\ \isactrlbold n\isaconst{Suc}\ {\isadigit{0}}{\isacharparenright}{\kern0pt}\ {\isasymlongrightarrow}\ \isavar{ent}\ \isabound{{\isasymDelta}}\ {\isacharparenleft}{\kern0pt}\isavar{NT}\ \isactrlbold {\isasymcdot}\ \isaconst{rga{\isachardot}{\kern0pt}cpFst}\ \isabound{k}{\isacharparenright}{\kern0pt}}%
}%
\SNIP{Hybrids-Paper-Statements:thm:gfold-snd-cite1c-and+1-0}{%
\isakeywordONE{thm}\isamarkupfalse%
\ gfold{\isacharunderscore}{\kern0pt}snd{\isacharunderscore}{\kern0pt}cite{\isadigit{1}}c{\isacharunderscore}{\kern0pt}and%
\isanewline%
}%
\SNIP{Hybrids-Paper-Statements:thm:gfold-snd-cite1c-and+1-1}{%
\isa{{\isasymlbrakk}\isaconst{gcalc{\isacharunderscore}{\kern0pt}sig}\ \isavar{W}\ \isavar{HS}\ \isavar{ent}{\isacharsemicolon}{\kern0pt}\ {\isasymforall}\isabound{{\isasymDelta}}\ \isabound{k}{\isachardot}{\kern0pt}\ \isaconst{wfcW}\ \isavar{W}\ \isabound{{\isasymDelta}}\ {\isasymlongrightarrow}\ {\isacharparenleft}{\kern0pt}{\isasymforall}\isabound{{\isasymphi}}{\isachardot}{\kern0pt}\ \isavar{ent}\ \isavar{Gk}\ \isabound{{\isasymphi}}\ {\isasymlongrightarrow}\ \isavar{ent}\ \isabound{{\isasymDelta}}\ \isabound{{\isasymphi}}{\isacharparenright}{\kern0pt}\ {\isasymlongrightarrow}\ \isaconst{wft}\ \isabound{k}\ {\isasymlongrightarrow}\ \isavar{ent}\ \isabound{{\isasymDelta}}\ {\isacharparenleft}{\kern0pt}\isabound{k}\ \isactrlbold N{\isacharparenright}{\kern0pt}\ {\isasymlongrightarrow}\ \isavar{ent}\ \isabound{{\isasymDelta}}\ {\isacharparenleft}{\kern0pt}\isaconst{rga{\isachardot}{\kern0pt}cmp}\ {\isacharparenleft}{\kern0pt}\isaconst{rga{\isachardot}{\kern0pt}cite{\isadigit{1}}cIdx}\ \isavar{P}{\isacharparenright}{\kern0pt}\ \isactrlbold {\isasymcdot}\ \isaconst{rga{\isachardot}{\kern0pt}cpPair}\ {\isacharparenleft}{\kern0pt}\isaconst{rga{\isachardot}{\kern0pt}cpSnd}\ \isabound{k}{\isacharparenright}{\kern0pt}\ {\isacharparenleft}{\kern0pt}\isaconst{rga{\isachardot}{\kern0pt}cpFst}\ {\isacharparenleft}{\kern0pt}\isaconst{rga{\isachardot}{\kern0pt}cpFst}\ \isabound{k}{\isacharparenright}{\kern0pt}{\isacharparenright}{\kern0pt}\ \isactrlbold {\isasymcdot}\ \isaconst{rga{\isachardot}{\kern0pt}cpSnd}\ {\isacharparenleft}{\kern0pt}\isaconst{rga{\isachardot}{\kern0pt}cpFst}\ \isabound{k}{\isacharparenright}{\kern0pt}\ \isactrlbold {\isasymnoteq}\ \isactrlbold {\isadigit{0}}{\isacharparenright}{\kern0pt}\ {\isasymlongrightarrow}\ \isavar{ent}\ \isabound{{\isasymDelta}}\ {\isacharparenleft}{\kern0pt}\isaconst{rga{\isachardot}{\kern0pt}ndAllT}\ \isavar{NT}\ {\isacharparenleft}{\kern0pt}\isaconst{rga{\isachardot}{\kern0pt}cpSnd}\ \isabound{k}{\isacharparenright}{\kern0pt}{\isacharparenright}{\kern0pt}\ {\isasymlongrightarrow}\ \isavar{ent}\ \isabound{{\isasymDelta}}\ {\isacharparenleft}{\kern0pt}\isaconst{rga{\isachardot}{\kern0pt}cmp}\ {\isacharparenleft}{\kern0pt}\isaconst{rga{\isachardot}{\kern0pt}validChkD}\ \isavar{Dt}{\isacharparenright}{\kern0pt}\ \isactrlbold {\isasymcdot}\ {\isacharparenleft}{\kern0pt}\isactrlbold S\ \isabound{k}{\isacharparenright}{\kern0pt}\ \isactrlbold {\isasymcdot}\ {\isacharparenleft}{\kern0pt}\isactrlbold S\ \isabound{k}{\isacharparenright}{\kern0pt}\ \isactrlbold {\isacharequal}{\kern0pt}\ \isactrlbold n\isaconst{Suc}\ {\isadigit{0}}{\isacharparenright}{\kern0pt}\ {\isasymlongrightarrow}\ \isavar{ent}\ \isabound{{\isasymDelta}}\ {\isacharparenleft}{\kern0pt}\isavar{NT}\ \isactrlbold {\isasymcdot}\ \isaconst{rga{\isachardot}{\kern0pt}cpFst}\ \isabound{k}{\isacharparenright}{\kern0pt}{\isasymrbrakk}\ {\isasymLongrightarrow}\ {\isasymforall}\isabound{{\isasymDelta}}\ \isabound{k}{\isachardot}{\kern0pt}\ \isaconst{wfcW}\ \isavar{W}\ \isabound{{\isasymDelta}}\ {\isasymlongrightarrow}\ {\isacharparenleft}{\kern0pt}{\isasymforall}\isabound{{\isasymphi}}{\isachardot}{\kern0pt}\ \isavar{ent}\ \isavar{Gk}\ \isabound{{\isasymphi}}\ {\isasymlongrightarrow}\ \isavar{ent}\ \isabound{{\isasymDelta}}\ \isabound{{\isasymphi}}{\isacharparenright}{\kern0pt}\ {\isasymlongrightarrow}\ \isaconst{wft}\ \isabound{k}\ {\isasymlongrightarrow}\ \isavar{ent}\ \isabound{{\isasymDelta}}\ {\isacharparenleft}{\kern0pt}\isabound{k}\ \isactrlbold N{\isacharparenright}{\kern0pt}\ {\isasymlongrightarrow}\ \isavar{ent}\ \isabound{{\isasymDelta}}\ {\isacharparenleft}{\kern0pt}\isaconst{rga{\isachardot}{\kern0pt}cmp}\ {\isacharparenleft}{\kern0pt}\isaconst{rga{\isachardot}{\kern0pt}cite{\isadigit{1}}cIdx}\ {\isacharparenleft}{\kern0pt}\isaconst{rga{\isachardot}{\kern0pt}andIdx}\ \isavar{P}\ \isavar{G}{\isacharparenright}{\kern0pt}{\isacharparenright}{\kern0pt}\ \isactrlbold {\isasymcdot}\ \isaconst{rga{\isachardot}{\kern0pt}cpPair}\ {\isacharparenleft}{\kern0pt}\isaconst{rga{\isachardot}{\kern0pt}cpSnd}\ \isabound{k}{\isacharparenright}{\kern0pt}\ {\isacharparenleft}{\kern0pt}\isaconst{rga{\isachardot}{\kern0pt}cpFst}\ {\isacharparenleft}{\kern0pt}\isaconst{rga{\isachardot}{\kern0pt}cpFst}\ \isabound{k}{\isacharparenright}{\kern0pt}{\isacharparenright}{\kern0pt}\ \isactrlbold {\isasymcdot}\ \isaconst{rga{\isachardot}{\kern0pt}cpSnd}\ {\isacharparenleft}{\kern0pt}\isaconst{rga{\isachardot}{\kern0pt}cpFst}\ \isabound{k}{\isacharparenright}{\kern0pt}\ \isactrlbold {\isasymnoteq}\ \isactrlbold {\isadigit{0}}{\isacharparenright}{\kern0pt}\ {\isasymlongrightarrow}\ \isavar{ent}\ \isabound{{\isasymDelta}}\ {\isacharparenleft}{\kern0pt}\isaconst{rga{\isachardot}{\kern0pt}ndAllT}\ \isavar{NT}\ {\isacharparenleft}{\kern0pt}\isaconst{rga{\isachardot}{\kern0pt}cpSnd}\ \isabound{k}{\isacharparenright}{\kern0pt}{\isacharparenright}{\kern0pt}\ {\isasymlongrightarrow}\ \isavar{ent}\ \isabound{{\isasymDelta}}\ {\isacharparenleft}{\kern0pt}\isaconst{rga{\isachardot}{\kern0pt}cmp}\ {\isacharparenleft}{\kern0pt}\isaconst{rga{\isachardot}{\kern0pt}validChkD}\ \isavar{Dt}{\isacharparenright}{\kern0pt}\ \isactrlbold {\isasymcdot}\ {\isacharparenleft}{\kern0pt}\isactrlbold S\ \isabound{k}{\isacharparenright}{\kern0pt}\ \isactrlbold {\isasymcdot}\ {\isacharparenleft}{\kern0pt}\isactrlbold S\ \isabound{k}{\isacharparenright}{\kern0pt}\ \isactrlbold {\isacharequal}{\kern0pt}\ \isactrlbold n\isaconst{Suc}\ {\isadigit{0}}{\isacharparenright}{\kern0pt}\ {\isasymlongrightarrow}\ \isavar{ent}\ \isabound{{\isasymDelta}}\ {\isacharparenleft}{\kern0pt}\isavar{NT}\ \isactrlbold {\isasymcdot}\ \isaconst{rga{\isachardot}{\kern0pt}cpFst}\ \isabound{k}{\isacharparenright}{\kern0pt}}%
}%
\SNIP{Hybrids-Paper-Statements:thm:gfold-snd-cite2c-and+1-0}{%
\isakeywordONE{thm}\isamarkupfalse%
\ gfold{\isacharunderscore}{\kern0pt}snd{\isacharunderscore}{\kern0pt}cite{\isadigit{2}}c{\isacharunderscore}{\kern0pt}and%
\isanewline%
}%
\SNIP{Hybrids-Paper-Statements:thm:gfold-snd-cite2c-and+1-1}{%
\isa{{\isasymlbrakk}\isaconst{gcalc{\isacharunderscore}{\kern0pt}sig}\ \isavar{W}\ \isavar{HS}\ \isavar{ent}{\isacharsemicolon}{\kern0pt}\ {\isasymforall}\isabound{{\isasymDelta}}\ \isabound{k}{\isachardot}{\kern0pt}\ \isaconst{wfcW}\ \isavar{W}\ \isabound{{\isasymDelta}}\ {\isasymlongrightarrow}\ {\isacharparenleft}{\kern0pt}{\isasymforall}\isabound{{\isasymphi}}{\isachardot}{\kern0pt}\ \isavar{ent}\ \isavar{Gk}\ \isabound{{\isasymphi}}\ {\isasymlongrightarrow}\ \isavar{ent}\ \isabound{{\isasymDelta}}\ \isabound{{\isasymphi}}{\isacharparenright}{\kern0pt}\ {\isasymlongrightarrow}\ \isaconst{wft}\ \isabound{k}\ {\isasymlongrightarrow}\ \isavar{ent}\ \isabound{{\isasymDelta}}\ {\isacharparenleft}{\kern0pt}\isabound{k}\ \isactrlbold N{\isacharparenright}{\kern0pt}\ {\isasymlongrightarrow}\ \isavar{ent}\ \isabound{{\isasymDelta}}\ {\isacharparenleft}{\kern0pt}\isaconst{rga{\isachardot}{\kern0pt}cmp}\ {\isacharparenleft}{\kern0pt}\isaconst{rga{\isachardot}{\kern0pt}cite{\isadigit{2}}cIdx}\ \isavar{P}{\isacharparenright}{\kern0pt}\ \isactrlbold {\isasymcdot}\ \isaconst{rga{\isachardot}{\kern0pt}cpPair}\ {\isacharparenleft}{\kern0pt}\isaconst{rga{\isachardot}{\kern0pt}cpSnd}\ \isabound{k}{\isacharparenright}{\kern0pt}\ {\isacharparenleft}{\kern0pt}\isaconst{rga{\isachardot}{\kern0pt}cpFst}\ {\isacharparenleft}{\kern0pt}\isaconst{rga{\isachardot}{\kern0pt}cpFst}\ \isabound{k}{\isacharparenright}{\kern0pt}{\isacharparenright}{\kern0pt}\ \isactrlbold {\isasymcdot}\ \isaconst{rga{\isachardot}{\kern0pt}cpSnd}\ {\isacharparenleft}{\kern0pt}\isaconst{rga{\isachardot}{\kern0pt}cpFst}\ \isabound{k}{\isacharparenright}{\kern0pt}\ \isactrlbold {\isasymnoteq}\ \isactrlbold {\isadigit{0}}{\isacharparenright}{\kern0pt}\ {\isasymlongrightarrow}\ \isavar{ent}\ \isabound{{\isasymDelta}}\ {\isacharparenleft}{\kern0pt}\isaconst{rga{\isachardot}{\kern0pt}ndAllT}\ \isavar{NT}\ {\isacharparenleft}{\kern0pt}\isaconst{rga{\isachardot}{\kern0pt}cpSnd}\ \isabound{k}{\isacharparenright}{\kern0pt}{\isacharparenright}{\kern0pt}\ {\isasymlongrightarrow}\ \isavar{ent}\ \isabound{{\isasymDelta}}\ {\isacharparenleft}{\kern0pt}\isaconst{rga{\isachardot}{\kern0pt}cmp}\ {\isacharparenleft}{\kern0pt}\isaconst{rga{\isachardot}{\kern0pt}validChkD}\ \isavar{Dt}{\isacharparenright}{\kern0pt}\ \isactrlbold {\isasymcdot}\ {\isacharparenleft}{\kern0pt}\isactrlbold S\ \isabound{k}{\isacharparenright}{\kern0pt}\ \isactrlbold {\isasymcdot}\ {\isacharparenleft}{\kern0pt}\isactrlbold S\ \isabound{k}{\isacharparenright}{\kern0pt}\ \isactrlbold {\isacharequal}{\kern0pt}\ \isactrlbold n\isaconst{Suc}\ {\isadigit{0}}{\isacharparenright}{\kern0pt}\ {\isasymlongrightarrow}\ \isavar{ent}\ \isabound{{\isasymDelta}}\ {\isacharparenleft}{\kern0pt}\isavar{NT}\ \isactrlbold {\isasymcdot}\ \isaconst{rga{\isachardot}{\kern0pt}cpFst}\ \isabound{k}{\isacharparenright}{\kern0pt}{\isasymrbrakk}\ {\isasymLongrightarrow}\ {\isasymforall}\isabound{{\isasymDelta}}\ \isabound{k}{\isachardot}{\kern0pt}\ \isaconst{wfcW}\ \isavar{W}\ \isabound{{\isasymDelta}}\ {\isasymlongrightarrow}\ {\isacharparenleft}{\kern0pt}{\isasymforall}\isabound{{\isasymphi}}{\isachardot}{\kern0pt}\ \isavar{ent}\ \isavar{Gk}\ \isabound{{\isasymphi}}\ {\isasymlongrightarrow}\ \isavar{ent}\ \isabound{{\isasymDelta}}\ \isabound{{\isasymphi}}{\isacharparenright}{\kern0pt}\ {\isasymlongrightarrow}\ \isaconst{wft}\ \isabound{k}\ {\isasymlongrightarrow}\ \isavar{ent}\ \isabound{{\isasymDelta}}\ {\isacharparenleft}{\kern0pt}\isabound{k}\ \isactrlbold N{\isacharparenright}{\kern0pt}\ {\isasymlongrightarrow}\ \isavar{ent}\ \isabound{{\isasymDelta}}\ {\isacharparenleft}{\kern0pt}\isaconst{rga{\isachardot}{\kern0pt}cmp}\ {\isacharparenleft}{\kern0pt}\isaconst{rga{\isachardot}{\kern0pt}cite{\isadigit{2}}cIdx}\ {\isacharparenleft}{\kern0pt}\isaconst{rga{\isachardot}{\kern0pt}andIdx}\ \isavar{P}\ \isavar{G}{\isacharparenright}{\kern0pt}{\isacharparenright}{\kern0pt}\ \isactrlbold {\isasymcdot}\ \isaconst{rga{\isachardot}{\kern0pt}cpPair}\ {\isacharparenleft}{\kern0pt}\isaconst{rga{\isachardot}{\kern0pt}cpSnd}\ \isabound{k}{\isacharparenright}{\kern0pt}\ {\isacharparenleft}{\kern0pt}\isaconst{rga{\isachardot}{\kern0pt}cpFst}\ {\isacharparenleft}{\kern0pt}\isaconst{rga{\isachardot}{\kern0pt}cpFst}\ \isabound{k}{\isacharparenright}{\kern0pt}{\isacharparenright}{\kern0pt}\ \isactrlbold {\isasymcdot}\ \isaconst{rga{\isachardot}{\kern0pt}cpSnd}\ {\isacharparenleft}{\kern0pt}\isaconst{rga{\isachardot}{\kern0pt}cpFst}\ \isabound{k}{\isacharparenright}{\kern0pt}\ \isactrlbold {\isasymnoteq}\ \isactrlbold {\isadigit{0}}{\isacharparenright}{\kern0pt}\ {\isasymlongrightarrow}\ \isavar{ent}\ \isabound{{\isasymDelta}}\ {\isacharparenleft}{\kern0pt}\isaconst{rga{\isachardot}{\kern0pt}ndAllT}\ \isavar{NT}\ {\isacharparenleft}{\kern0pt}\isaconst{rga{\isachardot}{\kern0pt}cpSnd}\ \isabound{k}{\isacharparenright}{\kern0pt}{\isacharparenright}{\kern0pt}\ {\isasymlongrightarrow}\ \isavar{ent}\ \isabound{{\isasymDelta}}\ {\isacharparenleft}{\kern0pt}\isaconst{rga{\isachardot}{\kern0pt}cmp}\ {\isacharparenleft}{\kern0pt}\isaconst{rga{\isachardot}{\kern0pt}validChkD}\ \isavar{Dt}{\isacharparenright}{\kern0pt}\ \isactrlbold {\isasymcdot}\ {\isacharparenleft}{\kern0pt}\isactrlbold S\ \isabound{k}{\isacharparenright}{\kern0pt}\ \isactrlbold {\isasymcdot}\ {\isacharparenleft}{\kern0pt}\isactrlbold S\ \isabound{k}{\isacharparenright}{\kern0pt}\ \isactrlbold {\isacharequal}{\kern0pt}\ \isactrlbold n\isaconst{Suc}\ {\isadigit{0}}{\isacharparenright}{\kern0pt}\ {\isasymlongrightarrow}\ \isavar{ent}\ \isabound{{\isasymDelta}}\ {\isacharparenleft}{\kern0pt}\isavar{NT}\ \isactrlbold {\isasymcdot}\ \isaconst{rga{\isachardot}{\kern0pt}cpFst}\ \isabound{k}{\isacharparenright}{\kern0pt}}%
}%
\SNIP{Hybrids-Paper-Statements:thm:gfold-snd-cite3c-and+1-0}{%
\isakeywordONE{thm}\isamarkupfalse%
\ gfold{\isacharunderscore}{\kern0pt}snd{\isacharunderscore}{\kern0pt}cite{\isadigit{3}}c{\isacharunderscore}{\kern0pt}and%
\isanewline%
}%
\SNIP{Hybrids-Paper-Statements:thm:gfold-snd-cite3c-and+1-1}{%
\isa{{\isasymlbrakk}\isaconst{gcalc{\isacharunderscore}{\kern0pt}sig}\ \isavar{W}\ \isavar{HS}\ \isavar{ent}{\isacharsemicolon}{\kern0pt}\ {\isasymforall}\isabound{{\isasymDelta}}\ \isabound{k}{\isachardot}{\kern0pt}\ \isaconst{wfcW}\ \isavar{W}\ \isabound{{\isasymDelta}}\ {\isasymlongrightarrow}\ {\isacharparenleft}{\kern0pt}{\isasymforall}\isabound{{\isasymphi}}{\isachardot}{\kern0pt}\ \isavar{ent}\ \isavar{Gk}\ \isabound{{\isasymphi}}\ {\isasymlongrightarrow}\ \isavar{ent}\ \isabound{{\isasymDelta}}\ \isabound{{\isasymphi}}{\isacharparenright}{\kern0pt}\ {\isasymlongrightarrow}\ \isaconst{wft}\ \isabound{k}\ {\isasymlongrightarrow}\ \isavar{ent}\ \isabound{{\isasymDelta}}\ {\isacharparenleft}{\kern0pt}\isabound{k}\ \isactrlbold N{\isacharparenright}{\kern0pt}\ {\isasymlongrightarrow}\ \isavar{ent}\ \isabound{{\isasymDelta}}\ {\isacharparenleft}{\kern0pt}\isaconst{rga{\isachardot}{\kern0pt}cmp}\ {\isacharparenleft}{\kern0pt}\isaconst{rga{\isachardot}{\kern0pt}cite{\isadigit{3}}cIdx}\ \isavar{P}{\isacharparenright}{\kern0pt}\ \isactrlbold {\isasymcdot}\ \isaconst{rga{\isachardot}{\kern0pt}cpPair}\ {\isacharparenleft}{\kern0pt}\isaconst{rga{\isachardot}{\kern0pt}cpSnd}\ \isabound{k}{\isacharparenright}{\kern0pt}\ {\isacharparenleft}{\kern0pt}\isaconst{rga{\isachardot}{\kern0pt}cpFst}\ {\isacharparenleft}{\kern0pt}\isaconst{rga{\isachardot}{\kern0pt}cpFst}\ \isabound{k}{\isacharparenright}{\kern0pt}{\isacharparenright}{\kern0pt}\ \isactrlbold {\isasymcdot}\ \isaconst{rga{\isachardot}{\kern0pt}cpSnd}\ {\isacharparenleft}{\kern0pt}\isaconst{rga{\isachardot}{\kern0pt}cpFst}\ \isabound{k}{\isacharparenright}{\kern0pt}\ \isactrlbold {\isasymnoteq}\ \isactrlbold {\isadigit{0}}{\isacharparenright}{\kern0pt}\ {\isasymlongrightarrow}\ \isavar{ent}\ \isabound{{\isasymDelta}}\ {\isacharparenleft}{\kern0pt}\isaconst{rga{\isachardot}{\kern0pt}ndAllT}\ \isavar{NT}\ {\isacharparenleft}{\kern0pt}\isaconst{rga{\isachardot}{\kern0pt}cpSnd}\ \isabound{k}{\isacharparenright}{\kern0pt}{\isacharparenright}{\kern0pt}\ {\isasymlongrightarrow}\ \isavar{ent}\ \isabound{{\isasymDelta}}\ {\isacharparenleft}{\kern0pt}\isaconst{rga{\isachardot}{\kern0pt}cmp}\ {\isacharparenleft}{\kern0pt}\isaconst{rga{\isachardot}{\kern0pt}validChkD}\ \isavar{Dt}{\isacharparenright}{\kern0pt}\ \isactrlbold {\isasymcdot}\ {\isacharparenleft}{\kern0pt}\isactrlbold S\ \isabound{k}{\isacharparenright}{\kern0pt}\ \isactrlbold {\isasymcdot}\ {\isacharparenleft}{\kern0pt}\isactrlbold S\ \isabound{k}{\isacharparenright}{\kern0pt}\ \isactrlbold {\isacharequal}{\kern0pt}\ \isactrlbold n\isaconst{Suc}\ {\isadigit{0}}{\isacharparenright}{\kern0pt}\ {\isasymlongrightarrow}\ \isavar{ent}\ \isabound{{\isasymDelta}}\ {\isacharparenleft}{\kern0pt}\isavar{NT}\ \isactrlbold {\isasymcdot}\ \isaconst{rga{\isachardot}{\kern0pt}cpFst}\ \isabound{k}{\isacharparenright}{\kern0pt}{\isasymrbrakk}\ {\isasymLongrightarrow}\ {\isasymforall}\isabound{{\isasymDelta}}\ \isabound{k}{\isachardot}{\kern0pt}\ \isaconst{wfcW}\ \isavar{W}\ \isabound{{\isasymDelta}}\ {\isasymlongrightarrow}\ {\isacharparenleft}{\kern0pt}{\isasymforall}\isabound{{\isasymphi}}{\isachardot}{\kern0pt}\ \isavar{ent}\ \isavar{Gk}\ \isabound{{\isasymphi}}\ {\isasymlongrightarrow}\ \isavar{ent}\ \isabound{{\isasymDelta}}\ \isabound{{\isasymphi}}{\isacharparenright}{\kern0pt}\ {\isasymlongrightarrow}\ \isaconst{wft}\ \isabound{k}\ {\isasymlongrightarrow}\ \isavar{ent}\ \isabound{{\isasymDelta}}\ {\isacharparenleft}{\kern0pt}\isabound{k}\ \isactrlbold N{\isacharparenright}{\kern0pt}\ {\isasymlongrightarrow}\ \isavar{ent}\ \isabound{{\isasymDelta}}\ {\isacharparenleft}{\kern0pt}\isaconst{rga{\isachardot}{\kern0pt}cmp}\ {\isacharparenleft}{\kern0pt}\isaconst{rga{\isachardot}{\kern0pt}cite{\isadigit{3}}cIdx}\ {\isacharparenleft}{\kern0pt}\isaconst{rga{\isachardot}{\kern0pt}andIdx}\ \isavar{P}\ \isavar{G}{\isacharparenright}{\kern0pt}{\isacharparenright}{\kern0pt}\ \isactrlbold {\isasymcdot}\ \isaconst{rga{\isachardot}{\kern0pt}cpPair}\ {\isacharparenleft}{\kern0pt}\isaconst{rga{\isachardot}{\kern0pt}cpSnd}\ \isabound{k}{\isacharparenright}{\kern0pt}\ {\isacharparenleft}{\kern0pt}\isaconst{rga{\isachardot}{\kern0pt}cpFst}\ {\isacharparenleft}{\kern0pt}\isaconst{rga{\isachardot}{\kern0pt}cpFst}\ \isabound{k}{\isacharparenright}{\kern0pt}{\isacharparenright}{\kern0pt}\ \isactrlbold {\isasymcdot}\ \isaconst{rga{\isachardot}{\kern0pt}cpSnd}\ {\isacharparenleft}{\kern0pt}\isaconst{rga{\isachardot}{\kern0pt}cpFst}\ \isabound{k}{\isacharparenright}{\kern0pt}\ \isactrlbold {\isasymnoteq}\ \isactrlbold {\isadigit{0}}{\isacharparenright}{\kern0pt}\ {\isasymlongrightarrow}\ \isavar{ent}\ \isabound{{\isasymDelta}}\ {\isacharparenleft}{\kern0pt}\isaconst{rga{\isachardot}{\kern0pt}ndAllT}\ \isavar{NT}\ {\isacharparenleft}{\kern0pt}\isaconst{rga{\isachardot}{\kern0pt}cpSnd}\ \isabound{k}{\isacharparenright}{\kern0pt}{\isacharparenright}{\kern0pt}\ {\isasymlongrightarrow}\ \isavar{ent}\ \isabound{{\isasymDelta}}\ {\isacharparenleft}{\kern0pt}\isaconst{rga{\isachardot}{\kern0pt}cmp}\ {\isacharparenleft}{\kern0pt}\isaconst{rga{\isachardot}{\kern0pt}validChkD}\ \isavar{Dt}{\isacharparenright}{\kern0pt}\ \isactrlbold {\isasymcdot}\ {\isacharparenleft}{\kern0pt}\isactrlbold S\ \isabound{k}{\isacharparenright}{\kern0pt}\ \isactrlbold {\isasymcdot}\ {\isacharparenleft}{\kern0pt}\isactrlbold S\ \isabound{k}{\isacharparenright}{\kern0pt}\ \isactrlbold {\isacharequal}{\kern0pt}\ \isactrlbold n\isaconst{Suc}\ {\isadigit{0}}{\isacharparenright}{\kern0pt}\ {\isasymlongrightarrow}\ \isavar{ent}\ \isabound{{\isasymDelta}}\ {\isacharparenleft}{\kern0pt}\isavar{NT}\ \isactrlbold {\isasymcdot}\ \isaconst{rga{\isachardot}{\kern0pt}cpFst}\ \isabound{k}{\isacharparenright}{\kern0pt}}%
}%
\SNIP{Hybrids-Paper-Statements:thm:gfold-tp+1-0}{%
\isakeywordONE{thm}\isamarkupfalse%
\ gfold{\isacharunderscore}{\kern0pt}tp%
\isanewline%
}%
\SNIP{Hybrids-Paper-Statements:thm:gfold-tp+1-1}{%
\isa{{\isasymlbrakk}\isaconst{gcalc{\isacharunderscore}{\kern0pt}sig}\ \isavar{W}\ \isavar{HS}\ \isavar{ent}{\isacharsemicolon}{\kern0pt}\ \isavar{W}\ \isavar{f}{\isacharsemicolon}{\kern0pt}\ \isavar{ent}\ \isavar{{\isasymGamma}}\ {\isacharparenleft}{\kern0pt}\isavar{a}\ \isactrlbold {\isacharequal}{\kern0pt}\ \isavar{b}{\isacharparenright}{\kern0pt}{\isacharsemicolon}{\kern0pt}\ \isavar{ent}\ \isavar{{\isasymGamma}}\ {\isacharparenleft}{\kern0pt}\isavar{f}\ \isactrlbold {\isasymcdot}\ \isavar{a}{\isacharparenright}{\kern0pt}{\isasymrbrakk}\ {\isasymLongrightarrow}\ \isavar{ent}\ \isavar{{\isasymGamma}}\ {\isacharparenleft}{\kern0pt}\isavar{f}\ \isactrlbold {\isasymcdot}\ \isavar{b}{\isacharparenright}{\kern0pt}}%
}%
\SNIP{Hybrids-Paper-Statements:thm:gfold-via3+1-0}{%
\isakeywordONE{thm}\isamarkupfalse%
\ gfold{\isacharunderscore}{\kern0pt}via{\isadigit{3}}%
\isanewline%
}%
\SNIP{Hybrids-Paper-Statements:thm:gfold-via3+1-1}{%
\isa{{\isasymlbrakk}\isaconst{gcalc{\isacharunderscore}{\kern0pt}sig}\ \isavar{W}\ \isavar{HS}\ \isavar{ent}{\isacharsemicolon}{\kern0pt}\ {\isasymAnd}\isabound{{\isasymDelta}}{\isachardot}{\kern0pt}\ {\isasymlbrakk}\isaconst{prf{\isacharunderscore}{\kern0pt}derives{\isachardot}{\kern0pt}entails}\ \isaconst{rga{\isachardot}{\kern0pt}derives}\ \isabound{{\isasymDelta}}\ \isavar{a}{\isacharsemicolon}{\kern0pt}\ \isaconst{prf{\isacharunderscore}{\kern0pt}derives{\isachardot}{\kern0pt}entails}\ \isaconst{rga{\isachardot}{\kern0pt}derives}\ \isabound{{\isasymDelta}}\ \isavar{b}{\isacharsemicolon}{\kern0pt}\ \isaconst{prf{\isacharunderscore}{\kern0pt}derives{\isachardot}{\kern0pt}entails}\ \isaconst{rga{\isachardot}{\kern0pt}derives}\ \isabound{{\isasymDelta}}\ \isavar{d}{\isasymrbrakk}\ {\isasymLongrightarrow}\ \isaconst{prf{\isacharunderscore}{\kern0pt}derives{\isachardot}{\kern0pt}entails}\ \isaconst{rga{\isachardot}{\kern0pt}derives}\ \isabound{{\isasymDelta}}\ \isavar{c}{\isacharsemicolon}{\kern0pt}\ \isavar{ent}\ \isavar{{\isasymGamma}}\ \isavar{a}{\isacharsemicolon}{\kern0pt}\ \isavar{ent}\ \isavar{{\isasymGamma}}\ \isavar{b}{\isacharsemicolon}{\kern0pt}\ \isavar{ent}\ \isavar{{\isasymGamma}}\ \isavar{d}{\isacharsemicolon}{\kern0pt}\ \isaconst{wft}\ \isavar{a}{\isacharsemicolon}{\kern0pt}\ \isaconst{wft}\ \isavar{b}{\isacharsemicolon}{\kern0pt}\ \isaconst{wft}\ \isavar{d}{\isasymrbrakk}\ {\isasymLongrightarrow}\ \isavar{ent}\ \isavar{{\isasymGamma}}\ \isavar{c}}%
}%
\SNIP{Hybrids-Paper-Statements:thm:gtg-sh-gcalc-sig+1-0}{%
\isakeywordONE{thm}\isamarkupfalse%
\ gtg{\isacharunderscore}{\kern0pt}sh{\isacharunderscore}{\kern0pt}gcalc{\isacharunderscore}{\kern0pt}sig%
\isanewline%
}%
\SNIP{Hybrids-Paper-Statements:thm:gtg-sh-gcalc-sig+1-1}{%
\isa{{\isasymlbrakk}\isaconst{gcalc{\isacharunderscore}{\kern0pt}sig}\ \isavar{W}\ \isavar{HS}\ \isavar{ent}{\isacharsemicolon}{\kern0pt}\ \isaconst{gtg{\isacharunderscore}{\kern0pt}cl}\ \isavar{W}\ \isavar{Ax}{\isasymrbrakk}\ {\isasymLongrightarrow}\ \isaconst{gcalc{\isacharunderscore}{\kern0pt}sig}\ \isavar{W}\ \isavar{HS}\ {\isacharparenleft}{\kern0pt}\isaconst{gtg{\isacharunderscore}{\kern0pt}sh}\ \isavar{Ax}\ \isavar{ent}{\isacharparenright}{\kern0pt}}%
}%
\SNIP{Hybrids-Paper-Statements:thm:sat-via1+1-0}{%
\isakeywordONE{thm}\isamarkupfalse%
\ sat{\isacharunderscore}{\kern0pt}via{\isadigit{1}}%
\isanewline%
}%
\SNIP{Hybrids-Paper-Statements:thm:sat-via1+1-1}{%
\isa{{\isasymlbrakk}\isaconst{gcalc{\isacharunderscore}{\kern0pt}sig}\ \isavar{W}\ \isavar{HS}\ \isavar{ent}{\isacharsemicolon}{\kern0pt}\ {\isasymAnd}\isabound{{\isasymDelta}}{\isachardot}{\kern0pt}\ \isaconst{prf{\isacharunderscore}{\kern0pt}derives{\isachardot}{\kern0pt}entails}\ \isaconst{rga{\isachardot}{\kern0pt}derives}\ \isabound{{\isasymDelta}}\ \isavar{a}\ {\isasymLongrightarrow}\ \isaconst{prf{\isacharunderscore}{\kern0pt}derives{\isachardot}{\kern0pt}entails}\ \isaconst{rga{\isachardot}{\kern0pt}derives}\ \isabound{{\isasymDelta}}\ \isavar{c}{\isacharsemicolon}{\kern0pt}\ \isavar{ent}\ \isavar{{\isasymGamma}}\ \isavar{a}{\isacharsemicolon}{\kern0pt}\ \isaconst{wft}\ \isavar{a}{\isasymrbrakk}\ {\isasymLongrightarrow}\ \isavar{ent}\ \isavar{{\isasymGamma}}\ \isavar{c}}%
}%
\SNIP{Hybrids-Paper-Statements:thm:sat-via2+1-0}{%
\isakeywordONE{thm}\isamarkupfalse%
\ sat{\isacharunderscore}{\kern0pt}via{\isadigit{2}}%
\isanewline%
}%
\SNIP{Hybrids-Paper-Statements:thm:sat-via2+1-1}{%
\isa{{\isasymlbrakk}\isaconst{gcalc{\isacharunderscore}{\kern0pt}sig}\ \isavar{W}\ \isavar{HS}\ \isavar{ent}{\isacharsemicolon}{\kern0pt}\ {\isasymAnd}\isabound{{\isasymDelta}}{\isachardot}{\kern0pt}\ {\isasymlbrakk}\isaconst{prf{\isacharunderscore}{\kern0pt}derives{\isachardot}{\kern0pt}entails}\ \isaconst{rga{\isachardot}{\kern0pt}derives}\ \isabound{{\isasymDelta}}\ \isavar{a}{\isacharsemicolon}{\kern0pt}\ \isaconst{prf{\isacharunderscore}{\kern0pt}derives{\isachardot}{\kern0pt}entails}\ \isaconst{rga{\isachardot}{\kern0pt}derives}\ \isabound{{\isasymDelta}}\ \isavar{b}{\isasymrbrakk}\ {\isasymLongrightarrow}\ \isaconst{prf{\isacharunderscore}{\kern0pt}derives{\isachardot}{\kern0pt}entails}\ \isaconst{rga{\isachardot}{\kern0pt}derives}\ \isabound{{\isasymDelta}}\ \isavar{c}{\isacharsemicolon}{\kern0pt}\ \isavar{ent}\ \isavar{{\isasymGamma}}\ \isavar{a}{\isacharsemicolon}{\kern0pt}\ \isavar{ent}\ \isavar{{\isasymGamma}}\ \isavar{b}{\isacharsemicolon}{\kern0pt}\ \isaconst{wft}\ \isavar{a}{\isacharsemicolon}{\kern0pt}\ \isaconst{wft}\ \isavar{b}{\isasymrbrakk}\ {\isasymLongrightarrow}\ \isavar{ent}\ \isavar{{\isasymGamma}}\ \isavar{c}}%
}%
\SNIP{Hybrids-Paper-Statements:thm:zsx-bic-neg+1-0}{%
\isakeywordONE{thm}\isamarkupfalse%
\ zsx{\isacharunderscore}{\kern0pt}bic{\isacharunderscore}{\kern0pt}neg%
\isanewline%
}%
\SNIP{Hybrids-Paper-Statements:thm:zsx-bic-neg+1-1}{%
\isa{{\isasymlbrakk}\isaconst{gcalc{\isacharunderscore}{\kern0pt}sig}\ \isavar{W}\ \isavar{HS}\ \isavar{ent}{\isacharsemicolon}{\kern0pt}\ \isaconst{gcalc{\isacharunderscore}{\kern0pt}sig{\isachardot}{\kern0pt}zsx{\isacharunderscore}{\kern0pt}bic}\ \isavar{ent}\ \isavar{{\isasymGamma}}\ \isavar{s}\ \isavar{t}{\isasymrbrakk}\ {\isasymLongrightarrow}\ \isaconst{gcalc{\isacharunderscore}{\kern0pt}sig{\isachardot}{\kern0pt}zsx{\isacharunderscore}{\kern0pt}bic}\ \isavar{ent}\ \isavar{{\isasymGamma}}\ {\isacharparenleft}{\kern0pt}\isactrlbold {\isasymnot}\isavar{s}{\isacharparenright}{\kern0pt}\ {\isacharparenleft}{\kern0pt}\isactrlbold {\isasymnot}\isavar{t}{\isacharparenright}{\kern0pt}}%
}%
\SNIP{Hybrids-Paper-Statements:thm:zsx-bic-or+1-0}{%
\isakeywordONE{thm}\isamarkupfalse%
\ zsx{\isacharunderscore}{\kern0pt}bic{\isacharunderscore}{\kern0pt}or%
\isanewline%
}%
\SNIP{Hybrids-Paper-Statements:thm:zsx-bic-or+1-1}{%
\isa{{\isasymlbrakk}\isaconst{gcalc{\isacharunderscore}{\kern0pt}sig}\ \isavar{W}\ \isavar{HS}\ \isavar{ent}{\isacharsemicolon}{\kern0pt}\ \isavar{W}\ \isavar{a}{\isacharsemicolon}{\kern0pt}\ \isavar{W}\ \isavar{b}{\isacharsemicolon}{\kern0pt}\ \isavar{W}\ \isavar{a{\isacharprime}{\kern0pt}}{\isacharsemicolon}{\kern0pt}\ \isavar{W}\ \isavar{b{\isacharprime}{\kern0pt}}{\isacharsemicolon}{\kern0pt}\ {\isasymAnd}\isabound{{\isasymDelta}}{\isachardot}{\kern0pt}\ {\isasymlbrakk}\isavar{{\isasymGamma}}\ {\isacharbar}{\kern0pt}{\isasymsubseteq}{\isacharbar}{\kern0pt}\ \isabound{{\isasymDelta}}{\isacharsemicolon}{\kern0pt}\ \isaconst{wfcW}\ \isavar{W}\ \isabound{{\isasymDelta}}{\isasymrbrakk}\ {\isasymLongrightarrow}\ \isaconst{gcalc{\isacharunderscore}{\kern0pt}sig{\isachardot}{\kern0pt}zsx{\isacharunderscore}{\kern0pt}bic}\ \isavar{ent}\ \isabound{{\isasymDelta}}\ \isavar{a}\ \isavar{a{\isacharprime}{\kern0pt}}{\isacharsemicolon}{\kern0pt}\ {\isasymAnd}\isabound{{\isasymDelta}}{\isachardot}{\kern0pt}\ {\isasymlbrakk}\isavar{{\isasymGamma}}\ {\isacharbar}{\kern0pt}{\isasymsubseteq}{\isacharbar}{\kern0pt}\ \isabound{{\isasymDelta}}{\isacharsemicolon}{\kern0pt}\ \isaconst{wfcW}\ \isavar{W}\ \isabound{{\isasymDelta}}{\isasymrbrakk}\ {\isasymLongrightarrow}\ \isaconst{gcalc{\isacharunderscore}{\kern0pt}sig{\isachardot}{\kern0pt}zsx{\isacharunderscore}{\kern0pt}bic}\ \isavar{ent}\ \isabound{{\isasymDelta}}\ \isavar{b}\ \isavar{b{\isacharprime}{\kern0pt}}{\isacharsemicolon}{\kern0pt}\ \isaconst{wfcW}\ \isavar{W}\ \isavar{{\isasymGamma}}{\isasymrbrakk}\ {\isasymLongrightarrow}\ \isaconst{gcalc{\isacharunderscore}{\kern0pt}sig{\isachardot}{\kern0pt}zsx{\isacharunderscore}{\kern0pt}bic}\ \isavar{ent}\ \isavar{{\isasymGamma}}\ {\isacharparenleft}{\kern0pt}\isavar{a}\ \isactrlbold {\isasymor}\ \isavar{b}{\isacharparenright}{\kern0pt}\ {\isacharparenleft}{\kern0pt}\isavar{a{\isacharprime}{\kern0pt}}\ \isactrlbold {\isasymor}\ \isavar{b{\isacharprime}{\kern0pt}}{\isacharparenright}{\kern0pt}}%
}%
\SNIP{Hybrids-Paper-Statements:thm:zsx-bic-trans+1-0}{%
\isakeywordONE{thm}\isamarkupfalse%
\ zsx{\isacharunderscore}{\kern0pt}bic{\isacharunderscore}{\kern0pt}trans%
\isanewline%
}%
\SNIP{Hybrids-Paper-Statements:thm:zsx-bic-trans+1-1}{%
\isa{{\isasymlbrakk}\isaconst{gcalc{\isacharunderscore}{\kern0pt}sig}\ \isavar{W}\ \isavar{HS}\ \isavar{ent}{\isacharsemicolon}{\kern0pt}\ \isaconst{gcalc{\isacharunderscore}{\kern0pt}sig{\isachardot}{\kern0pt}zsx{\isacharunderscore}{\kern0pt}bic}\ \isavar{ent}\ \isavar{{\isasymGamma}}\ \isavar{a}\ \isavar{b}{\isacharsemicolon}{\kern0pt}\ \isaconst{gcalc{\isacharunderscore}{\kern0pt}sig{\isachardot}{\kern0pt}zsx{\isacharunderscore}{\kern0pt}bic}\ \isavar{ent}\ \isavar{{\isasymGamma}}\ \isavar{b}\ \isavar{c}{\isasymrbrakk}\ {\isasymLongrightarrow}\ \isaconst{gcalc{\isacharunderscore}{\kern0pt}sig{\isachardot}{\kern0pt}zsx{\isacharunderscore}{\kern0pt}bic}\ \isavar{ent}\ \isavar{{\isasymGamma}}\ \isavar{a}\ \isavar{c}}%
}%
\SNIP{Hybrids-Paper-Statements:thm:g-via0+3-0}{%
\isakeywordONE{thm}\isamarkupfalse%
\ g{\isacharunderscore}{\kern0pt}via{\isadigit{0}}%
\isanewline%
}%
\SNIP{Hybrids-Paper-Statements:thm:g-via0+3-1}{%
\isa{{\isasymlbrakk}\isaconst{gcalc{\isacharunderscore}{\kern0pt}sig}\ \isavar{W}\ \isavar{HS}\ \isavar{ent}{\isacharsemicolon}{\kern0pt}\ {\isasymAnd}\isabound{{\isasymDelta}}{\isachardot}{\kern0pt}\ \isaconst{prf{\isacharunderscore}{\kern0pt}derives{\isachardot}{\kern0pt}entails}\ \isaconst{rga{\isachardot}{\kern0pt}derives}\ \isabound{{\isasymDelta}}\ \isavar{c}{\isasymrbrakk}\ {\isasymLongrightarrow}\ \isavar{ent}\ \isavar{{\isasymGamma}}\ \isavar{c}}%
}%
\SNIP{Hybrids-Paper-Statements:thm:g-wff+3-0}{%
\isakeywordONE{thm}\isamarkupfalse%
\ g{\isacharunderscore}{\kern0pt}wff%
\isanewline%
}%
\SNIP{Hybrids-Paper-Statements:thm:g-wff+3-1}{%
\isa{{\isasymlbrakk}\isaconst{gcalc{\isacharunderscore}{\kern0pt}sig}\ \isavar{W}\ \isavar{HS}\ \isavar{ent}{\isacharsemicolon}{\kern0pt}\ \isavar{ent}\ \isavar{{\isasymGamma}}\ \isavar{c}{\isasymrbrakk}\ {\isasymLongrightarrow}\ \isavar{W}\ \isavar{c}}%
}%
\SNIP{Hybrids-Paper-Statements:thm:ir-allE+11-0}{%
\isakeywordONE{thm}\isamarkupfalse%
\ ir{\isacharunderscore}{\kern0pt}allE%
\isanewline%
}%
\SNIP{Hybrids-Paper-Statements:thm:ir-allE+11-1}{%
\isa{{\isasymlbrakk}\isaconst{gcalc{\isacharunderscore}{\kern0pt}sig}\ \isavar{W}\ \isavar{HS}\ \isavar{ent}{\isacharsemicolon}{\kern0pt}\ \isavar{ent}\ \isavar{{\isasymGamma}}\ {\isacharparenleft}{\kern0pt}\isactrlbold A\ \isactrlbold {\isasymcdot}\ \isavar{f}{\isacharparenright}{\kern0pt}{\isacharsemicolon}{\kern0pt}\ \isavar{ent}\ \isavar{{\isasymGamma}}\ {\isacharparenleft}{\kern0pt}\isavar{a}\ \isactrlbold N{\isacharparenright}{\kern0pt}{\isasymrbrakk}\ {\isasymLongrightarrow}\ \isavar{ent}\ \isavar{{\isasymGamma}}\ {\isacharparenleft}{\kern0pt}\isavar{f}\ \isactrlbold {\isasymcdot}\ \isavar{a}{\isacharparenright}{\kern0pt}}%
}%
\SNIP{Hybrids-Paper-Statements:thm:ir-allI+11-0}{%
\isakeywordONE{thm}\isamarkupfalse%
\ ir{\isacharunderscore}{\kern0pt}allI%
\isanewline%
}%
\SNIP{Hybrids-Paper-Statements:thm:ir-allI+11-1}{%
\isa{{\isasymlbrakk}\isaconst{gcalc{\isacharunderscore}{\kern0pt}sig}\ \isavar{W}\ \isavar{HS}\ \isavar{ent}{\isacharsemicolon}{\kern0pt}\ \isavar{ent}\ {\isacharparenleft}{\kern0pt}\isactrlbold v\isactrlsub {\isadigit{0}}\ \isactrlbold N\ {\isasymtriangleright}\ {\isasymupharpoonleft}\isavar{{\isasymGamma}}{\isacharparenright}{\kern0pt}\ {\isacharparenleft}{\kern0pt}{\isacharparenleft}{\kern0pt}{\isasymupharpoonleft}\isavar{f}{\isacharparenright}{\kern0pt}\ \isactrlbold {\isasymcdot}\ \isactrlbold v\isactrlsub {\isadigit{0}}{\isacharparenright}{\kern0pt}{\isasymrbrakk}\ {\isasymLongrightarrow}\ \isavar{ent}\ \isavar{{\isasymGamma}}\ {\isacharparenleft}{\kern0pt}\isactrlbold A\ \isactrlbold {\isasymcdot}\ \isavar{f}{\isacharparenright}{\kern0pt}}%
}%
\SNIP{Hybrids-Paper-Statements:thm:ir-boolI+7-0}{%
\isakeywordONE{thm}\isamarkupfalse%
\ ir{\isacharunderscore}{\kern0pt}boolI%
\isanewline%
}%
\SNIP{Hybrids-Paper-Statements:thm:ir-boolI+7-1}{%
\isa{{\isasymlbrakk}\isaconst{gcalc{\isacharunderscore}{\kern0pt}sig}\ \isavar{W}\ \isavar{HS}\ \isavar{ent}{\isacharsemicolon}{\kern0pt}\ \isavar{ent}\ \isavar{{\isasymGamma}}\ {\isacharparenleft}{\kern0pt}\isavar{a}\ \isactrlbold {\isasymor}\ \isactrlbold {\isasymnot}\isavar{a}{\isacharparenright}{\kern0pt}{\isasymrbrakk}\ {\isasymLongrightarrow}\ \isavar{ent}\ \isavar{{\isasymGamma}}\ {\isacharparenleft}{\kern0pt}\isavar{a}\ \isactrlbold B{\isacharparenright}{\kern0pt}}%
}%
\SNIP{Hybrids-Paper-Statements:thm:ir-conv+8-0}{%
\isakeywordONE{thm}\isamarkupfalse%
\ ir{\isacharunderscore}{\kern0pt}conv%
\isanewline%
}%
\SNIP{Hybrids-Paper-Statements:thm:ir-conv+8-1}{%
\isa{{\isasymlbrakk}\isaconst{gcalc{\isacharunderscore}{\kern0pt}sig}\ \isavar{W}\ \isavar{HS}\ \isavar{ent}{\isacharsemicolon}{\kern0pt}\ \isavar{ent}\ \isavar{{\isasymGamma}}\ \isavar{c{\isacharprime}{\kern0pt}}{\isacharsemicolon}{\kern0pt}\ \isavar{HS}\ \isavar{c}\ \isavar{c{\isacharprime}{\kern0pt}}{\isasymrbrakk}\ {\isasymLongrightarrow}\ \isavar{ent}\ \isavar{{\isasymGamma}}\ \isavar{c}}%
}%
\SNIP{Hybrids-Paper-Statements:thm:ir-convE+8-0}{%
\isakeywordONE{thm}\isamarkupfalse%
\ ir{\isacharunderscore}{\kern0pt}convE%
\isanewline%
}%
\SNIP{Hybrids-Paper-Statements:thm:ir-convE+8-1}{%
\isa{{\isasymlbrakk}\isaconst{gcalc{\isacharunderscore}{\kern0pt}sig}\ \isavar{W}\ \isavar{HS}\ \isavar{ent}{\isacharsemicolon}{\kern0pt}\ \isavar{ent}\ \isavar{{\isasymGamma}}\ \isavar{c}{\isacharsemicolon}{\kern0pt}\ \isavar{HS}\ \isavar{c}\ \isavar{c{\isacharprime}{\kern0pt}}{\isasymrbrakk}\ {\isasymLongrightarrow}\ \isavar{ent}\ \isavar{{\isasymGamma}}\ \isavar{c{\isacharprime}{\kern0pt}}}%
}%
\SNIP{Hybrids-Paper-Statements:thm:ir-conv-neg+7-0}{%
\isakeywordONE{thm}\isamarkupfalse%
\ ir{\isacharunderscore}{\kern0pt}conv{\isacharunderscore}{\kern0pt}neg%
\isanewline%
}%
\SNIP{Hybrids-Paper-Statements:thm:ir-conv-neg+7-1}{%
\isa{{\isasymlbrakk}\isaconst{gcalc{\isacharunderscore}{\kern0pt}sig}\ \isavar{W}\ \isavar{HS}\ \isavar{ent}{\isacharsemicolon}{\kern0pt}\ \isavar{ent}\ \isavar{{\isasymGamma}}\ {\isacharparenleft}{\kern0pt}\isactrlbold {\isasymnot}\isavar{c{\isacharprime}{\kern0pt}}{\isacharparenright}{\kern0pt}{\isacharsemicolon}{\kern0pt}\ \isavar{HS}\ \isavar{c}\ \isavar{c{\isacharprime}{\kern0pt}}{\isasymrbrakk}\ {\isasymLongrightarrow}\ \isavar{ent}\ \isavar{{\isasymGamma}}\ {\isacharparenleft}{\kern0pt}\isactrlbold {\isasymnot}\isavar{c}{\isacharparenright}{\kern0pt}}%
}%
\SNIP{Hybrids-Paper-Statements:thm:ir-conv-negE+7-0}{%
\isakeywordONE{thm}\isamarkupfalse%
\ ir{\isacharunderscore}{\kern0pt}conv{\isacharunderscore}{\kern0pt}negE%
\isanewline%
}%
\SNIP{Hybrids-Paper-Statements:thm:ir-conv-negE+7-1}{%
\isa{{\isasymlbrakk}\isaconst{gcalc{\isacharunderscore}{\kern0pt}sig}\ \isavar{W}\ \isavar{HS}\ \isavar{ent}{\isacharsemicolon}{\kern0pt}\ \isavar{ent}\ \isavar{{\isasymGamma}}\ {\isacharparenleft}{\kern0pt}\isactrlbold {\isasymnot}\isavar{c}{\isacharparenright}{\kern0pt}{\isacharsemicolon}{\kern0pt}\ \isavar{HS}\ \isavar{c}\ \isavar{c{\isacharprime}{\kern0pt}}{\isasymrbrakk}\ {\isasymLongrightarrow}\ \isavar{ent}\ \isavar{{\isasymGamma}}\ {\isacharparenleft}{\kern0pt}\isactrlbold {\isasymnot}\isavar{c{\isacharprime}{\kern0pt}}{\isacharparenright}{\kern0pt}}%
}%
\SNIP{Hybrids-Paper-Statements:thm:ir-cut+9-0}{%
\isakeywordONE{thm}\isamarkupfalse%
\ ir{\isacharunderscore}{\kern0pt}cut%
\isanewline%
}%
\SNIP{Hybrids-Paper-Statements:thm:ir-cut+9-1}{%
\isa{{\isasymlbrakk}\isaconst{gcalc{\isacharunderscore}{\kern0pt}sig}\ \isavar{W}\ \isavar{HS}\ \isavar{ent}{\isacharsemicolon}{\kern0pt}\ \isavar{ent}\ \isavar{{\isasymGamma}}\ \isavar{a}{\isacharsemicolon}{\kern0pt}\ \isavar{ent}\ {\isacharparenleft}{\kern0pt}\isavar{a}\ {\isasymtriangleright}\ \isavar{{\isasymGamma}}{\isacharparenright}{\kern0pt}\ \isavar{c}{\isasymrbrakk}\ {\isasymLongrightarrow}\ \isavar{ent}\ \isavar{{\isasymGamma}}\ \isavar{c}}%
}%
\SNIP{Hybrids-Paper-Statements:thm:ir-disjE1+9-0}{%
\isakeywordONE{thm}\isamarkupfalse%
\ ir{\isacharunderscore}{\kern0pt}disjE{\isadigit{1}}%
\isanewline%
}%
\SNIP{Hybrids-Paper-Statements:thm:ir-disjE1+9-1}{%
\isa{{\isasymlbrakk}\isaconst{gcalc{\isacharunderscore}{\kern0pt}sig}\ \isavar{W}\ \isavar{HS}\ \isavar{ent}{\isacharsemicolon}{\kern0pt}\ \isavar{ent}\ \isavar{{\isasymGamma}}\ {\isacharparenleft}{\kern0pt}\isavar{a}\ \isactrlbold {\isasymor}\ \isavar{b}{\isacharparenright}{\kern0pt}{\isacharsemicolon}{\kern0pt}\ \isavar{ent}\ {\isacharparenleft}{\kern0pt}\isavar{a}\ {\isasymtriangleright}\ \isavar{{\isasymGamma}}{\isacharparenright}{\kern0pt}\ \isavar{c}{\isacharsemicolon}{\kern0pt}\ \isavar{ent}\ {\isacharparenleft}{\kern0pt}\isavar{b}\ {\isasymtriangleright}\ \isavar{{\isasymGamma}}{\isacharparenright}{\kern0pt}\ \isavar{c}{\isasymrbrakk}\ {\isasymLongrightarrow}\ \isavar{ent}\ \isavar{{\isasymGamma}}\ \isavar{c}}%
}%
\SNIP{Hybrids-Paper-Statements:thm:ir-disjE2+9-0}{%
\isakeywordONE{thm}\isamarkupfalse%
\ ir{\isacharunderscore}{\kern0pt}disjE{\isadigit{2}}%
\isanewline%
}%
\SNIP{Hybrids-Paper-Statements:thm:ir-disjE2+9-1}{%
\isa{{\isasymlbrakk}\isaconst{gcalc{\isacharunderscore}{\kern0pt}sig}\ \isavar{W}\ \isavar{HS}\ \isavar{ent}{\isacharsemicolon}{\kern0pt}\ \isavar{ent}\ \isavar{{\isasymGamma}}\ {\isacharparenleft}{\kern0pt}\isactrlbold {\isasymnot}{\isacharparenleft}{\kern0pt}\isavar{a}\ \isactrlbold {\isasymor}\ \isavar{b}{\isacharparenright}{\kern0pt}{\isacharparenright}{\kern0pt}{\isasymrbrakk}\ {\isasymLongrightarrow}\ \isavar{ent}\ \isavar{{\isasymGamma}}\ {\isacharparenleft}{\kern0pt}\isactrlbold {\isasymnot}\isavar{a}{\isacharparenright}{\kern0pt}}%
}%
\SNIP{Hybrids-Paper-Statements:thm:ir-disjE3+9-0}{%
\isakeywordONE{thm}\isamarkupfalse%
\ ir{\isacharunderscore}{\kern0pt}disjE{\isadigit{3}}%
\isanewline%
}%
\SNIP{Hybrids-Paper-Statements:thm:ir-disjE3+9-1}{%
\isa{{\isasymlbrakk}\isaconst{gcalc{\isacharunderscore}{\kern0pt}sig}\ \isavar{W}\ \isavar{HS}\ \isavar{ent}{\isacharsemicolon}{\kern0pt}\ \isavar{ent}\ \isavar{{\isasymGamma}}\ {\isacharparenleft}{\kern0pt}\isactrlbold {\isasymnot}{\isacharparenleft}{\kern0pt}\isavar{a}\ \isactrlbold {\isasymor}\ \isavar{b}{\isacharparenright}{\kern0pt}{\isacharparenright}{\kern0pt}{\isasymrbrakk}\ {\isasymLongrightarrow}\ \isavar{ent}\ \isavar{{\isasymGamma}}\ {\isacharparenleft}{\kern0pt}\isactrlbold {\isasymnot}\isavar{b}{\isacharparenright}{\kern0pt}}%
}%
\SNIP{Hybrids-Paper-Statements:thm:ir-disjI1+10-0}{%
\isakeywordONE{thm}\isamarkupfalse%
\ ir{\isacharunderscore}{\kern0pt}disjI{\isadigit{1}}%
\isanewline%
}%
\SNIP{Hybrids-Paper-Statements:thm:ir-disjI1+10-1}{%
\isa{{\isasymlbrakk}\isaconst{gcalc{\isacharunderscore}{\kern0pt}sig}\ \isavar{W}\ \isavar{HS}\ \isavar{ent}{\isacharsemicolon}{\kern0pt}\ \isavar{ent}\ \isavar{{\isasymGamma}}\ \isavar{a}{\isacharsemicolon}{\kern0pt}\ \isavar{W}\ \isavar{b}{\isasymrbrakk}\ {\isasymLongrightarrow}\ \isavar{ent}\ \isavar{{\isasymGamma}}\ {\isacharparenleft}{\kern0pt}\isavar{a}\ \isactrlbold {\isasymor}\ \isavar{b}{\isacharparenright}{\kern0pt}}%
}%
\SNIP{Hybrids-Paper-Statements:thm:ir-disjI2+10-0}{%
\isakeywordONE{thm}\isamarkupfalse%
\ ir{\isacharunderscore}{\kern0pt}disjI{\isadigit{2}}%
\isanewline%
}%
\SNIP{Hybrids-Paper-Statements:thm:ir-disjI2+10-1}{%
\isa{{\isasymlbrakk}\isaconst{gcalc{\isacharunderscore}{\kern0pt}sig}\ \isavar{W}\ \isavar{HS}\ \isavar{ent}{\isacharsemicolon}{\kern0pt}\ \isavar{ent}\ \isavar{{\isasymGamma}}\ \isavar{b}{\isacharsemicolon}{\kern0pt}\ \isavar{W}\ \isavar{a}{\isasymrbrakk}\ {\isasymLongrightarrow}\ \isavar{ent}\ \isavar{{\isasymGamma}}\ {\isacharparenleft}{\kern0pt}\isavar{a}\ \isactrlbold {\isasymor}\ \isavar{b}{\isacharparenright}{\kern0pt}}%
}%
\SNIP{Hybrids-Paper-Statements:thm:ir-disjI3+9-0}{%
\isakeywordONE{thm}\isamarkupfalse%
\ ir{\isacharunderscore}{\kern0pt}disjI{\isadigit{3}}%
\isanewline%
}%
\SNIP{Hybrids-Paper-Statements:thm:ir-disjI3+9-1}{%
\isa{{\isasymlbrakk}\isaconst{gcalc{\isacharunderscore}{\kern0pt}sig}\ \isavar{W}\ \isavar{HS}\ \isavar{ent}{\isacharsemicolon}{\kern0pt}\ \isavar{ent}\ \isavar{{\isasymGamma}}\ {\isacharparenleft}{\kern0pt}\isactrlbold {\isasymnot}\isavar{a}{\isacharparenright}{\kern0pt}{\isacharsemicolon}{\kern0pt}\ \isavar{ent}\ \isavar{{\isasymGamma}}\ {\isacharparenleft}{\kern0pt}\isactrlbold {\isasymnot}\isavar{b}{\isacharparenright}{\kern0pt}{\isasymrbrakk}\ {\isasymLongrightarrow}\ \isavar{ent}\ \isavar{{\isasymGamma}}\ {\isacharparenleft}{\kern0pt}\isactrlbold {\isasymnot}{\isacharparenleft}{\kern0pt}\isavar{a}\ \isactrlbold {\isasymor}\ \isavar{b}{\isacharparenright}{\kern0pt}{\isacharparenright}{\kern0pt}}%
}%
\SNIP{Hybrids-Paper-Statements:thm:ir-dnegE+9-0}{%
\isakeywordONE{thm}\isamarkupfalse%
\ ir{\isacharunderscore}{\kern0pt}dnegE%
\isanewline%
}%
\SNIP{Hybrids-Paper-Statements:thm:ir-dnegE+9-1}{%
\isa{{\isasymlbrakk}\isaconst{gcalc{\isacharunderscore}{\kern0pt}sig}\ \isavar{W}\ \isavar{HS}\ \isavar{ent}{\isacharsemicolon}{\kern0pt}\ \isavar{ent}\ \isavar{{\isasymGamma}}\ {\isacharparenleft}{\kern0pt}\isactrlbold {\isasymnot}\isactrlbold {\isasymnot}\isavar{a}{\isacharparenright}{\kern0pt}{\isasymrbrakk}\ {\isasymLongrightarrow}\ \isavar{ent}\ \isavar{{\isasymGamma}}\ \isavar{a}}%
}%
\SNIP{Hybrids-Paper-Statements:thm:ir-dnegI+9-0}{%
\isakeywordONE{thm}\isamarkupfalse%
\ ir{\isacharunderscore}{\kern0pt}dnegI%
\isanewline%
}%
\SNIP{Hybrids-Paper-Statements:thm:ir-dnegI+9-1}{%
\isa{{\isasymlbrakk}\isaconst{gcalc{\isacharunderscore}{\kern0pt}sig}\ \isavar{W}\ \isavar{HS}\ \isavar{ent}{\isacharsemicolon}{\kern0pt}\ \isavar{ent}\ \isavar{{\isasymGamma}}\ \isavar{a}{\isasymrbrakk}\ {\isasymLongrightarrow}\ \isavar{ent}\ \isavar{{\isasymGamma}}\ {\isacharparenleft}{\kern0pt}\isactrlbold {\isasymnot}\isactrlbold {\isasymnot}\isavar{a}{\isacharparenright}{\kern0pt}}%
}%
\SNIP{Hybrids-Paper-Statements:thm:ir-eqTI+8-0}{%
\isakeywordONE{thm}\isamarkupfalse%
\ ir{\isacharunderscore}{\kern0pt}eqTI%
\isanewline%
}%
\SNIP{Hybrids-Paper-Statements:thm:ir-eqTI+8-1}{%
\isa{{\isasymlbrakk}\isaconst{gcalc{\isacharunderscore}{\kern0pt}sig}\ \isavar{W}\ \isavar{HS}\ \isavar{ent}{\isacharsemicolon}{\kern0pt}\ \isavar{ent}\ \isavar{{\isasymGamma}}\ {\isacharparenleft}{\kern0pt}\isavar{a}\ \isactrlbold N{\isacharparenright}{\kern0pt}{\isacharsemicolon}{\kern0pt}\ \isavar{ent}\ \isavar{{\isasymGamma}}\ {\isacharparenleft}{\kern0pt}\isavar{b}\ \isactrlbold N{\isacharparenright}{\kern0pt}{\isasymrbrakk}\ {\isasymLongrightarrow}\ \isavar{ent}\ \isavar{{\isasymGamma}}\ {\isacharparenleft}{\kern0pt}\isavar{a}\ \isactrlbold {\isacharequal}{\kern0pt}\ \isavar{b}\ \isactrlbold B{\isacharparenright}{\kern0pt}}%
}%
\SNIP{Hybrids-Paper-Statements:thm:ir-hyp+9-0}{%
\isakeywordONE{thm}\isamarkupfalse%
\ ir{\isacharunderscore}{\kern0pt}hyp%
\isanewline%
}%
\SNIP{Hybrids-Paper-Statements:thm:ir-hyp+9-1}{%
\isa{{\isasymlbrakk}\isaconst{gcalc{\isacharunderscore}{\kern0pt}sig}\ \isavar{W}\ \isavar{HS}\ \isavar{ent}{\isacharsemicolon}{\kern0pt}\ \isavar{W}\ \isavar{c}{\isasymrbrakk}\ {\isasymLongrightarrow}\ \isavar{ent}\ {\isacharparenleft}{\kern0pt}\isavar{c}\ {\isasymtriangleright}\ \isavar{{\isasymGamma}}{\isacharparenright}{\kern0pt}\ \isavar{c}}%
}%
\SNIP{Hybrids-Paper-Statements:thm:ir-impI-bool+7-0}{%
\isakeywordONE{thm}\isamarkupfalse%
\ ir{\isacharunderscore}{\kern0pt}impI{\isacharunderscore}{\kern0pt}bool%
\isanewline%
}%
\SNIP{Hybrids-Paper-Statements:thm:ir-impI-bool+7-1}{%
\isa{{\isasymlbrakk}\isaconst{gcalc{\isacharunderscore}{\kern0pt}sig}\ \isavar{W}\ \isavar{HS}\ \isavar{ent}{\isacharsemicolon}{\kern0pt}\ \isavar{ent}\ \isavar{{\isasymGamma}}\ {\isacharparenleft}{\kern0pt}\isavar{a}\ \isactrlbold B{\isacharparenright}{\kern0pt}{\isacharsemicolon}{\kern0pt}\ \isavar{ent}\ {\isacharparenleft}{\kern0pt}\isavar{a}\ {\isasymtriangleright}\ \isavar{{\isasymGamma}}{\isacharparenright}{\kern0pt}\ \isavar{c}{\isasymrbrakk}\ {\isasymLongrightarrow}\ \isavar{ent}\ \isavar{{\isasymGamma}}\ {\isacharparenleft}{\kern0pt}\isavar{a}\ \isactrlbold {\isasymlongrightarrow}\ \isavar{c}{\isacharparenright}{\kern0pt}}%
}%
\SNIP{Hybrids-Paper-Statements:thm:ir-impTI+8-0}{%
\isakeywordONE{thm}\isamarkupfalse%
\ ir{\isacharunderscore}{\kern0pt}impTI%
\isanewline%
}%
\SNIP{Hybrids-Paper-Statements:thm:ir-impTI+8-1}{%
\isa{{\isasymlbrakk}\isaconst{gcalc{\isacharunderscore}{\kern0pt}sig}\ \isavar{W}\ \isavar{HS}\ \isavar{ent}{\isacharsemicolon}{\kern0pt}\ \isavar{ent}\ \isavar{{\isasymGamma}}\ {\isacharparenleft}{\kern0pt}\isavar{a}\ \isactrlbold B{\isacharparenright}{\kern0pt}{\isacharsemicolon}{\kern0pt}\ \isavar{ent}\ \isavar{{\isasymGamma}}\ {\isacharparenleft}{\kern0pt}\isavar{b}\ \isactrlbold B{\isacharparenright}{\kern0pt}{\isasymrbrakk}\ {\isasymLongrightarrow}\ \isavar{ent}\ \isavar{{\isasymGamma}}\ {\isacharparenleft}{\kern0pt}\isavar{a}\ \isactrlbold {\isasymlongrightarrow}\ \isavar{b}\ \isactrlbold B{\isacharparenright}{\kern0pt}}%
}%
\SNIP{Hybrids-Paper-Statements:thm:ir-mp+7-0}{%
\isakeywordONE{thm}\isamarkupfalse%
\ ir{\isacharunderscore}{\kern0pt}mp%
\isanewline%
}%
\SNIP{Hybrids-Paper-Statements:thm:ir-mp+7-1}{%
\isa{{\isasymlbrakk}\isaconst{gcalc{\isacharunderscore}{\kern0pt}sig}\ \isavar{W}\ \isavar{HS}\ \isavar{ent}{\isacharsemicolon}{\kern0pt}\ \isavar{ent}\ \isavar{{\isasymGamma}}\ {\isacharparenleft}{\kern0pt}\isavar{a}\ \isactrlbold {\isasymlongrightarrow}\ \isavar{c}{\isacharparenright}{\kern0pt}{\isacharsemicolon}{\kern0pt}\ \isavar{ent}\ \isavar{{\isasymGamma}}\ \isavar{a}{\isacharsemicolon}{\kern0pt}\ \isavar{W}\ \isavar{c}{\isasymrbrakk}\ {\isasymLongrightarrow}\ \isavar{ent}\ \isavar{{\isasymGamma}}\ \isavar{c}}%
}%
\SNIP{Hybrids-Paper-Statements:thm:ir-negE+10-0}{%
\isakeywordONE{thm}\isamarkupfalse%
\ ir{\isacharunderscore}{\kern0pt}negE%
\isanewline%
}%
\SNIP{Hybrids-Paper-Statements:thm:ir-negE+10-1}{%
\isa{{\isasymlbrakk}\isaconst{gcalc{\isacharunderscore}{\kern0pt}sig}\ \isavar{W}\ \isavar{HS}\ \isavar{ent}{\isacharsemicolon}{\kern0pt}\ \isavar{ent}\ \isavar{{\isasymGamma}}\ {\isacharparenleft}{\kern0pt}\isactrlbold {\isasymnot}\isavar{a}{\isacharparenright}{\kern0pt}{\isacharsemicolon}{\kern0pt}\ \isavar{ent}\ \isavar{{\isasymGamma}}\ \isavar{a}{\isacharsemicolon}{\kern0pt}\ \isavar{W}\ \isavar{c}{\isasymrbrakk}\ {\isasymLongrightarrow}\ \isavar{ent}\ \isavar{{\isasymGamma}}\ \isavar{c}}%
}%
\SNIP{Hybrids-Paper-Statements:thm:ir-negTI+8-0}{%
\isakeywordONE{thm}\isamarkupfalse%
\ ir{\isacharunderscore}{\kern0pt}negTI%
\isanewline%
}%
\SNIP{Hybrids-Paper-Statements:thm:ir-negTI+8-1}{%
\isa{{\isasymlbrakk}\isaconst{gcalc{\isacharunderscore}{\kern0pt}sig}\ \isavar{W}\ \isavar{HS}\ \isavar{ent}{\isacharsemicolon}{\kern0pt}\ \isavar{ent}\ \isavar{{\isasymGamma}}\ {\isacharparenleft}{\kern0pt}\isavar{a}\ \isactrlbold B{\isacharparenright}{\kern0pt}{\isasymrbrakk}\ {\isasymLongrightarrow}\ \isavar{ent}\ \isavar{{\isasymGamma}}\ {\isacharparenleft}{\kern0pt}\isactrlbold {\isasymnot}\isavar{a}\ \isactrlbold B{\isacharparenright}{\kern0pt}}%
}%
\SNIP{Hybrids-Paper-Statements:thm:ir-not-allE+8-0}{%
\isakeywordONE{thm}\isamarkupfalse%
\ ir{\isacharunderscore}{\kern0pt}not{\isacharunderscore}{\kern0pt}allE%
\isanewline%
}%
\SNIP{Hybrids-Paper-Statements:thm:ir-not-allE+8-1}{%
\isa{{\isasymlbrakk}\isaconst{gcalc{\isacharunderscore}{\kern0pt}sig}\ \isavar{W}\ \isavar{HS}\ \isavar{ent}{\isacharsemicolon}{\kern0pt}\ \isavar{ent}\ \isavar{{\isasymGamma}}\ {\isacharparenleft}{\kern0pt}\isactrlbold {\isasymnot}\isactrlbold A\ \isactrlbold {\isasymcdot}\ \isavar{f}{\isacharparenright}{\kern0pt}{\isacharsemicolon}{\kern0pt}\ \isavar{ent}\ {\isacharparenleft}{\kern0pt}\isactrlbold v\isactrlsub {\isadigit{0}}\ \isactrlbold N\ {\isasymtriangleright}\ \isactrlbold {\isasymnot}{\isacharparenleft}{\kern0pt}{\isasymupharpoonleft}\isavar{f}{\isacharparenright}{\kern0pt}\ \isactrlbold {\isasymcdot}\ \isactrlbold v\isactrlsub {\isadigit{0}}\ {\isasymtriangleright}\ {\isasymupharpoonleft}\isavar{{\isasymGamma}}{\isacharparenright}{\kern0pt}\ {\isacharparenleft}{\kern0pt}{\isasymupharpoonleft}\isavar{c}{\isacharparenright}{\kern0pt}{\isasymrbrakk}\ {\isasymLongrightarrow}\ \isavar{ent}\ \isavar{{\isasymGamma}}\ \isavar{c}}%
}%
\SNIP{Hybrids-Paper-Statements:thm:ir-not-allI+8-0}{%
\isakeywordONE{thm}\isamarkupfalse%
\ ir{\isacharunderscore}{\kern0pt}not{\isacharunderscore}{\kern0pt}allI%
\isanewline%
}%
\SNIP{Hybrids-Paper-Statements:thm:ir-not-allI+8-1}{%
\isa{{\isasymlbrakk}\isaconst{gcalc{\isacharunderscore}{\kern0pt}sig}\ \isavar{W}\ \isavar{HS}\ \isavar{ent}{\isacharsemicolon}{\kern0pt}\ \isavar{ent}\ \isavar{{\isasymGamma}}\ {\isacharparenleft}{\kern0pt}\isactrlbold {\isasymnot}\isavar{f}\ \isactrlbold {\isasymcdot}\ \isavar{a}{\isacharparenright}{\kern0pt}{\isacharsemicolon}{\kern0pt}\ \isavar{ent}\ \isavar{{\isasymGamma}}\ {\isacharparenleft}{\kern0pt}\isavar{a}\ \isactrlbold N{\isacharparenright}{\kern0pt}{\isasymrbrakk}\ {\isasymLongrightarrow}\ \isavar{ent}\ \isavar{{\isasymGamma}}\ {\isacharparenleft}{\kern0pt}\isactrlbold {\isasymnot}\isactrlbold A\ \isactrlbold {\isasymcdot}\ \isavar{f}{\isacharparenright}{\kern0pt}}%
}%
\SNIP{Hybrids-Paper-Statements:thm:ir-orTI+7-0}{%
\isakeywordONE{thm}\isamarkupfalse%
\ ir{\isacharunderscore}{\kern0pt}orTI%
\isanewline%
}%
\SNIP{Hybrids-Paper-Statements:thm:ir-orTI+7-1}{%
\isa{{\isasymlbrakk}\isaconst{gcalc{\isacharunderscore}{\kern0pt}sig}\ \isavar{W}\ \isavar{HS}\ \isavar{ent}{\isacharsemicolon}{\kern0pt}\ \isavar{ent}\ \isavar{{\isasymGamma}}\ {\isacharparenleft}{\kern0pt}\isavar{a}\ \isactrlbold B{\isacharparenright}{\kern0pt}{\isacharsemicolon}{\kern0pt}\ \isavar{ent}\ \isavar{{\isasymGamma}}\ {\isacharparenleft}{\kern0pt}\isavar{b}\ \isactrlbold B{\isacharparenright}{\kern0pt}{\isasymrbrakk}\ {\isasymLongrightarrow}\ \isavar{ent}\ \isavar{{\isasymGamma}}\ {\isacharparenleft}{\kern0pt}\isavar{a}\ \isactrlbold {\isasymor}\ \isavar{b}\ \isactrlbold B{\isacharparenright}{\kern0pt}}%
}%
\SNIP{Hybrids-Paper-Statements:thm:ir-sub1+9-0}{%
\isakeywordONE{thm}\isamarkupfalse%
\ ir{\isacharunderscore}{\kern0pt}sub{\isadigit{1}}%
\isanewline%
}%
\SNIP{Hybrids-Paper-Statements:thm:ir-sub1+9-1}{%
\isa{{\isasymlbrakk}\isaconst{gcalc{\isacharunderscore}{\kern0pt}sig}\ \isavar{W}\ \isavar{HS}\ \isavar{ent}{\isacharsemicolon}{\kern0pt}\ \isavar{ent}\ \isavar{{\isasymGamma}}\ \isavar{c}{\isacharsemicolon}{\kern0pt}\ \isaconst{wfcW}\ \isavar{W}\ \isavar{{\isasymGamma}}{\isacharsemicolon}{\kern0pt}\ \isavar{W}\ \isavar{s}{\isasymrbrakk}\ {\isasymLongrightarrow}\ \isavar{ent}\ {\isacharparenleft}{\kern0pt}{\isacharbrackleft}{\kern0pt}\isavar{v}{\isasymZpinj}\isavar{s}{\isacharbrackright}{\kern0pt}\isavar{{\isasymGamma}}{\isacharparenright}{\kern0pt}\ {\isacharparenleft}{\kern0pt}{\isacharbrackleft}{\kern0pt}\isavar{v}{\isasymZpinj}\isavar{s}{\isacharbrackright}{\kern0pt}\isavar{c}{\isacharparenright}{\kern0pt}}%
}%
\SNIP{Hybrids-Paper-Statements:thm:ir-subf+9-0}{%
\isakeywordONE{thm}\isamarkupfalse%
\ ir{\isacharunderscore}{\kern0pt}subf%
\isanewline%
}%
\SNIP{Hybrids-Paper-Statements:thm:ir-subf+9-1}{%
\isa{{\isasymlbrakk}\isaconst{gcalc{\isacharunderscore}{\kern0pt}sig}\ \isavar{W}\ \isavar{HS}\ \isavar{ent}{\isacharsemicolon}{\kern0pt}\ \isavar{ent}\ \isavar{{\isasymGamma}}\ \isavar{c}{\isacharsemicolon}{\kern0pt}\ \isaconst{wfcW}\ \isavar{W}\ \isavar{{\isasymGamma}}{\isacharsemicolon}{\kern0pt}\ {\isasymAnd}\isabound{v}{\isachardot}{\kern0pt}\ \isavar{W}\ {\isacharparenleft}{\kern0pt}\isavar{{\isasymsigma}}\ \isabound{v}{\isacharparenright}{\kern0pt}{\isasymrbrakk}\ {\isasymLongrightarrow}\ \isavar{ent}\ {\isacharparenleft}{\kern0pt}{\isacharparenleft}{\kern0pt}{\isasymdownharpoonleft}{\isacharparenright}{\kern0pt}\ \isavar{{\isasymsigma}}\ {\isacharbar}{\kern0pt}{\isacharbackquote}{\kern0pt}{\isacharbar}{\kern0pt}\ \isavar{{\isasymGamma}}{\isacharparenright}{\kern0pt}\ {\isacharparenleft}{\kern0pt}\isavar{{\isasymsigma}}\ {\isasymdownharpoonleft}\ \isavar{c}{\isacharparenright}{\kern0pt}}%
}%
\SNIP{Hybrids-Paper-Statements:thm:ir-suc-ne0+11-0}{%
\isakeywordONE{thm}\isamarkupfalse%
\ ir{\isacharunderscore}{\kern0pt}suc{\isacharunderscore}{\kern0pt}ne{\isadigit{0}}%
\isanewline%
}%
\SNIP{Hybrids-Paper-Statements:thm:ir-suc-ne0+11-1}{%
\isa{{\isasymlbrakk}\isaconst{gcalc{\isacharunderscore}{\kern0pt}sig}\ \isavar{W}\ \isavar{HS}\ \isavar{ent}{\isacharsemicolon}{\kern0pt}\ \isavar{ent}\ \isavar{{\isasymGamma}}\ {\isacharparenleft}{\kern0pt}\isavar{a}\ \isactrlbold N{\isacharparenright}{\kern0pt}{\isasymrbrakk}\ {\isasymLongrightarrow}\ \isavar{ent}\ \isavar{{\isasymGamma}}\ {\isacharparenleft}{\kern0pt}\isactrlbold S\ \isavar{a}\ \isactrlbold {\isasymnoteq}\ \isactrlbold {\isadigit{0}}{\isacharparenright}{\kern0pt}}%
}%
\SNIP{Hybrids-Paper-Statements:thm:ir-weaken0+6-0}{%
\isakeywordONE{thm}\isamarkupfalse%
\ ir{\isacharunderscore}{\kern0pt}weaken{\isadigit{0}}%
\isanewline%
}%
\SNIP{Hybrids-Paper-Statements:thm:ir-weaken0+6-1}{%
\isa{{\isasymlbrakk}\isaconst{gcalc{\isacharunderscore}{\kern0pt}sig}\ \isavar{W}\ \isavar{HS}\ \isavar{ent}{\isacharsemicolon}{\kern0pt}\ \isavar{ent}\ {\isasymemptyset}\ \isavar{c}{\isasymrbrakk}\ {\isasymLongrightarrow}\ \isavar{ent}\ \isavar{{\isasymGamma}}\ \isavar{c}}%
}%
\SNIP{Hybrids-Paper-Statements:thm:ir-weaken-sub+7-0}{%
\isakeywordONE{thm}\isamarkupfalse%
\ ir{\isacharunderscore}{\kern0pt}weaken{\isacharunderscore}{\kern0pt}sub%
\isanewline%
}%
\SNIP{Hybrids-Paper-Statements:thm:ir-weaken-sub+7-1}{%
\isa{{\isasymlbrakk}\isaconst{gcalc{\isacharunderscore}{\kern0pt}sig}\ \isavar{W}\ \isavar{HS}\ \isavar{ent}{\isacharsemicolon}{\kern0pt}\ \isavar{ent}\ \isavar{{\isasymGamma}}\ \isavar{c}{\isacharsemicolon}{\kern0pt}\ \isavar{{\isasymGamma}}\ {\isacharbar}{\kern0pt}{\isasymsubseteq}{\isacharbar}{\kern0pt}\ \isavar{{\isasymDelta}}{\isasymrbrakk}\ {\isasymLongrightarrow}\ \isavar{ent}\ \isavar{{\isasymDelta}}\ \isavar{c}}%
}%
\SNIP{Hybrids-Paper-Statements:thm:rga-embed+3-0}{%
\isakeywordONE{thm}\isamarkupfalse%
\ rga{\isacharunderscore}{\kern0pt}embed%
\isanewline%
}%
\SNIP{Hybrids-Paper-Statements:thm:rga-embed+3-1}{%
\isa{{\isasymlbrakk}\isaconst{gcalc{\isacharunderscore}{\kern0pt}sig}\ \isavar{W}\ \isavar{HS}\ \isavar{ent}{\isacharsemicolon}{\kern0pt}\ \isaconst{prf{\isacharunderscore}{\kern0pt}derives{\isachardot}{\kern0pt}entails}\ \isaconst{rga{\isachardot}{\kern0pt}derives}\ \isavar{H}\ \isavar{c}{\isasymrbrakk}\ {\isasymLongrightarrow}\ \isavar{ent}\ \isavar{H}\ \isavar{c}}%
}%
\SNIP{Hybrids-Paper-Statements:context:gcalc-sig-beta+1-0}{%
\isakeywordONE{context}\isamarkupfalse%
\ gcalc{\isacharunderscore}{\kern0pt}sig{\isacharunderscore}{\kern0pt}beta%
}%
\SNIP{Hybrids-Paper-Statements:thm:gfold-acc-0+1-0}{%
\isakeywordONE{thm}\isamarkupfalse%
\ gfold{\isacharunderscore}{\kern0pt}acc{\isacharunderscore}{\kern0pt}{\isadigit{0}}%
\isanewline%
}%
\SNIP{Hybrids-Paper-Statements:thm:gfold-acc-0+1-1}{%
\isa{{\isasymlbrakk}\isaconst{gcalc{\isacharunderscore}{\kern0pt}sig{\isacharunderscore}{\kern0pt}beta}\ \isavar{W}\ \isavar{HS}\ \isavar{ent}{\isacharsemicolon}{\kern0pt}\ \isaconst{wfcW}\ \isavar{W}\ \isavar{{\isasymGamma}}{\isacharsemicolon}{\kern0pt}\ \isavar{W}\ \isavar{m}{\isasymrbrakk}\ {\isasymLongrightarrow}\ \isavar{ent}\ \isavar{{\isasymGamma}}\ {\isacharparenleft}{\kern0pt}\isaconst{rga{\isachardot}{\kern0pt}gfold{\isacharunderscore}{\kern0pt}acc}\ \isavar{m}\ \isactrlbold {\isadigit{0}}{\isacharparenright}{\kern0pt}}%
}%
\SNIP{Hybrids-Paper-Statements:thm:gfold-acc-E+1-0}{%
\isakeywordONE{thm}\isamarkupfalse%
\ gfold{\isacharunderscore}{\kern0pt}acc{\isacharunderscore}{\kern0pt}E%
\isanewline%
}%
\SNIP{Hybrids-Paper-Statements:thm:gfold-acc-E+1-1}{%
\isa{{\isasymlbrakk}\isaconst{gcalc{\isacharunderscore}{\kern0pt}sig{\isacharunderscore}{\kern0pt}beta}\ \isavar{W}\ \isavar{HS}\ \isavar{ent}{\isacharsemicolon}{\kern0pt}\ \isavar{ent}\ \isavar{{\isasymGamma}}\ {\isacharparenleft}{\kern0pt}\isaconst{rga{\isachardot}{\kern0pt}gfold{\isacharunderscore}{\kern0pt}acc}\ \isavar{m}\ \isavar{x}{\isacharparenright}{\kern0pt}{\isacharsemicolon}{\kern0pt}\ \isavar{ent}\ \isavar{{\isasymGamma}}\ {\isacharparenleft}{\kern0pt}\isavar{y}\ \isactrlbold N{\isacharparenright}{\kern0pt}{\isacharsemicolon}{\kern0pt}\ \isavar{ent}\ \isavar{{\isasymGamma}}\ {\isacharparenleft}{\kern0pt}\isaconst{rga{\isachardot}{\kern0pt}gapSub}\ {\isacharparenleft}{\kern0pt}\isactrlbold S\ \isavar{y}{\isacharparenright}{\kern0pt}\ \isavar{x}\ \isactrlbold {\isacharequal}{\kern0pt}\ \isactrlbold {\isadigit{0}}{\isacharparenright}{\kern0pt}{\isacharsemicolon}{\kern0pt}\ \isavar{W}\ \isavar{m}{\isasymrbrakk}\ {\isasymLongrightarrow}\ \isavar{ent}\ \isavar{{\isasymGamma}}\ {\isacharparenleft}{\kern0pt}\isavar{m}\ \isactrlbold {\isasymcdot}\ \isavar{y}{\isacharparenright}{\kern0pt}}%
}%
\SNIP{Hybrids-Paper-Statements:thm:gfold-acc-S+1-0}{%
\isakeywordONE{thm}\isamarkupfalse%
\ gfold{\isacharunderscore}{\kern0pt}acc{\isacharunderscore}{\kern0pt}S%
\isanewline%
}%
\SNIP{Hybrids-Paper-Statements:thm:gfold-acc-S+1-1}{%
\isa{{\isasymlbrakk}\isaconst{gcalc{\isacharunderscore}{\kern0pt}sig{\isacharunderscore}{\kern0pt}beta}\ \isavar{W}\ \isavar{HS}\ \isavar{ent}{\isacharsemicolon}{\kern0pt}\ \isaconst{wfcW}\ \isavar{W}\ \isavar{{\isasymGamma}}{\isacharsemicolon}{\kern0pt}\ \isavar{W}\ \isavar{m}{\isacharsemicolon}{\kern0pt}\ \isaconst{wft}\ \isavar{n}{\isacharsemicolon}{\kern0pt}\ \isavar{ent}\ \isavar{{\isasymGamma}}\ {\isacharparenleft}{\kern0pt}\isavar{n}\ \isactrlbold N{\isacharparenright}{\kern0pt}{\isacharsemicolon}{\kern0pt}\ \isavar{ent}\ \isavar{{\isasymGamma}}\ {\isacharparenleft}{\kern0pt}\isaconst{rga{\isachardot}{\kern0pt}gfold{\isacharunderscore}{\kern0pt}acc}\ \isavar{m}\ \isavar{n}{\isacharparenright}{\kern0pt}{\isacharsemicolon}{\kern0pt}\ \isavar{ent}\ \isavar{{\isasymGamma}}\ {\isacharparenleft}{\kern0pt}\isavar{m}\ \isactrlbold {\isasymcdot}\ \isavar{n}{\isacharparenright}{\kern0pt}{\isasymrbrakk}\ {\isasymLongrightarrow}\ \isavar{ent}\ \isavar{{\isasymGamma}}\ {\isacharparenleft}{\kern0pt}\isaconst{rga{\isachardot}{\kern0pt}gfold{\isacharunderscore}{\kern0pt}acc}\ \isavar{m}\ {\isacharparenleft}{\kern0pt}\isactrlbold S\ \isavar{n}{\isacharparenright}{\kern0pt}{\isacharparenright}{\kern0pt}}%
}%
\SNIP{Hybrids-Paper-Statements:thm:gfold-all-E+1-0}{%
\isakeywordONE{thm}\isamarkupfalse%
\ gfold{\isacharunderscore}{\kern0pt}all{\isacharunderscore}{\kern0pt}E%
\isanewline%
}%
\SNIP{Hybrids-Paper-Statements:thm:gfold-all-E+1-1}{%
\isa{{\isasymlbrakk}\isaconst{gcalc{\isacharunderscore}{\kern0pt}sig{\isacharunderscore}{\kern0pt}beta}\ \isavar{W}\ \isavar{HS}\ \isavar{ent}{\isacharsemicolon}{\kern0pt}\ \isaconst{Syntax{\isacharunderscore}{\kern0pt}Term{\isachardot}{\kern0pt}closed}\ \isavar{NT}{\isacharsemicolon}{\kern0pt}\ \isavar{W}\ \isavar{NT}{\isacharsemicolon}{\kern0pt}\ \isavar{ent}\ \isavar{{\isasymGamma}}\ {\isacharparenleft}{\kern0pt}\isaconst{rga{\isachardot}{\kern0pt}ndAllT}\ \isavar{NT}\ \isavar{l}{\isacharparenright}{\kern0pt}{\isacharsemicolon}{\kern0pt}\ \isavar{ent}\ \isavar{{\isasymGamma}}\ {\isacharparenleft}{\kern0pt}\isavar{m}\ \isactrlbold N{\isacharparenright}{\kern0pt}{\isacharsemicolon}{\kern0pt}\ \isavar{ent}\ \isavar{{\isasymGamma}}\ {\isacharparenleft}{\kern0pt}\isaconst{rga{\isachardot}{\kern0pt}gapSub}\ {\isacharparenleft}{\kern0pt}\isactrlbold S\ \isavar{m}{\isacharparenright}{\kern0pt}\ {\isacharparenleft}{\kern0pt}\isaconst{rga{\isachardot}{\kern0pt}cmp}\ \isaconst{rga{\isachardot}{\kern0pt}length{\isacharunderscore}{\kern0pt}encIdx}\ \isactrlbold {\isasymcdot}\ \isavar{l}\ \isactrlbold {\isasymcdot}\ \isavar{l}{\isacharparenright}{\kern0pt}\ \isactrlbold {\isacharequal}{\kern0pt}\ \isactrlbold {\isadigit{0}}{\isacharparenright}{\kern0pt}{\isasymrbrakk}\ {\isasymLongrightarrow}\ \isavar{ent}\ \isavar{{\isasymGamma}}\ {\isacharparenleft}{\kern0pt}\isavar{NT}\ \isactrlbold {\isasymcdot}\ \isaconst{rga{\isachardot}{\kern0pt}lstIdx}\ \isavar{l}\ \isavar{m}{\isacharparenright}{\kern0pt}}%
}%
\SNIP{Hybrids-Paper-Statements:thm:gfold-all-cons+1-0}{%
\isakeywordONE{thm}\isamarkupfalse%
\ gfold{\isacharunderscore}{\kern0pt}all{\isacharunderscore}{\kern0pt}cons%
\isanewline%
}%
\SNIP{Hybrids-Paper-Statements:thm:gfold-all-cons+1-1}{%
\isa{{\isasymlbrakk}\isaconst{gcalc{\isacharunderscore}{\kern0pt}sig{\isacharunderscore}{\kern0pt}beta}\ \isavar{W}\ \isavar{HS}\ \isavar{ent}{\isacharsemicolon}{\kern0pt}\ \isaconst{Syntax{\isacharunderscore}{\kern0pt}Term{\isachardot}{\kern0pt}closed}\ \isavar{NT}{\isacharsemicolon}{\kern0pt}\ \isavar{W}\ \isavar{NT}{\isacharsemicolon}{\kern0pt}\ \isaconst{wfcW}\ \isavar{W}\ \isavar{{\isasymGamma}}{\isacharsemicolon}{\kern0pt}\ \isavar{ent}\ \isavar{{\isasymGamma}}\ {\isacharparenleft}{\kern0pt}\isavar{h}\ \isactrlbold N{\isacharparenright}{\kern0pt}{\isacharsemicolon}{\kern0pt}\ \isavar{ent}\ \isavar{{\isasymGamma}}\ {\isacharparenleft}{\kern0pt}\isavar{t}\ \isactrlbold N{\isacharparenright}{\kern0pt}{\isacharsemicolon}{\kern0pt}\ \isaconst{wft}\ \isavar{h}{\isacharsemicolon}{\kern0pt}\ \isaconst{wft}\ \isavar{t}{\isacharsemicolon}{\kern0pt}\ \isavar{ent}\ \isavar{{\isasymGamma}}\ {\isacharparenleft}{\kern0pt}\isavar{NT}\ \isactrlbold {\isasymcdot}\ \isavar{h}{\isacharparenright}{\kern0pt}{\isacharsemicolon}{\kern0pt}\ \isavar{ent}\ \isavar{{\isasymGamma}}\ {\isacharparenleft}{\kern0pt}\isaconst{rga{\isachardot}{\kern0pt}ndAllT}\ \isavar{NT}\ \isavar{t}{\isacharparenright}{\kern0pt}{\isasymrbrakk}\ {\isasymLongrightarrow}\ \isavar{ent}\ \isavar{{\isasymGamma}}\ {\isacharparenleft}{\kern0pt}\isaconst{rga{\isachardot}{\kern0pt}ndAllT}\ \isavar{NT}\ {\isacharparenleft}{\kern0pt}\isaconst{rga{\isachardot}{\kern0pt}lstCons}\ \isavar{h}\ \isavar{t}{\isacharparenright}{\kern0pt}{\isacharparenright}{\kern0pt}}%
}%
\SNIP{Hybrids-Paper-Statements:thm:gfold-all-nil+1-0}{%
\isakeywordONE{thm}\isamarkupfalse%
\ gfold{\isacharunderscore}{\kern0pt}all{\isacharunderscore}{\kern0pt}nil%
\isanewline%
}%
\SNIP{Hybrids-Paper-Statements:thm:gfold-all-nil+1-1}{%
\isa{{\isasymlbrakk}\isaconst{gcalc{\isacharunderscore}{\kern0pt}sig{\isacharunderscore}{\kern0pt}beta}\ \isavar{W}\ \isavar{HS}\ \isavar{ent}{\isacharsemicolon}{\kern0pt}\ \isaconst{Syntax{\isacharunderscore}{\kern0pt}Term{\isachardot}{\kern0pt}closed}\ \isavar{NT}{\isacharsemicolon}{\kern0pt}\ \isavar{W}\ \isavar{NT}{\isacharsemicolon}{\kern0pt}\ \isaconst{wfcW}\ \isavar{W}\ \isavar{{\isasymGamma}}{\isasymrbrakk}\ {\isasymLongrightarrow}\ \isavar{ent}\ \isavar{{\isasymGamma}}\ {\isacharparenleft}{\kern0pt}\isaconst{rga{\isachardot}{\kern0pt}ndAllT}\ \isavar{NT}\ \isactrlbold {\isadigit{0}}{\isacharparenright}{\kern0pt}}%
}%
\SNIP{Hybrids-Paper-Statements:thm:gfold-ball-nE+1-0}{%
\isakeywordONE{thm}\isamarkupfalse%
\ gfold{\isacharunderscore}{\kern0pt}ball{\isacharunderscore}{\kern0pt}nE%
\isanewline%
}%
\SNIP{Hybrids-Paper-Statements:thm:gfold-ball-nE+1-1}{%
\isa{{\isasymlbrakk}\isaconst{gcalc{\isacharunderscore}{\kern0pt}sig{\isacharunderscore}{\kern0pt}beta}\ \isavar{W}\ \isavar{HS}\ \isavar{ent}{\isacharsemicolon}{\kern0pt}\ \isavar{ent}\ \isavar{{\isasymGamma}}\ {\isacharparenleft}{\kern0pt}\isactrlbold {\isasymnot}\isaconst{rga{\isachardot}{\kern0pt}gfold{\isacharunderscore}{\kern0pt}ball}\ \isavar{n}\ \isavar{Bd}{\isacharparenright}{\kern0pt}{\isacharsemicolon}{\kern0pt}\ \isaconst{wfcW}\ \isavar{W}\ \isavar{{\isasymGamma}}{\isacharsemicolon}{\kern0pt}\ {\isasymAnd}\isabound{{\isasymDelta}}\ \isabound{x}{\isachardot}{\kern0pt}\ {\isasymlbrakk}\isaconst{wfcW}\ \isavar{W}\ \isabound{{\isasymDelta}}{\isacharsemicolon}{\kern0pt}\ {\isasymAnd}\isabound{{\isasymphi}}{\isachardot}{\kern0pt}\ \isavar{ent}\ \isavar{{\isasymGamma}}\ \isabound{{\isasymphi}}\ {\isasymLongrightarrow}\ \isavar{ent}\ \isabound{{\isasymDelta}}\ \isabound{{\isasymphi}}{\isacharsemicolon}{\kern0pt}\ \isaconst{wft}\ \isabound{x}{\isacharsemicolon}{\kern0pt}\ \isavar{ent}\ \isabound{{\isasymDelta}}\ {\isacharparenleft}{\kern0pt}\isabound{x}\ \isactrlbold N{\isacharparenright}{\kern0pt}{\isacharsemicolon}{\kern0pt}\ \isavar{ent}\ \isabound{{\isasymDelta}}\ {\isacharparenleft}{\kern0pt}\isaconst{rga{\isachardot}{\kern0pt}gapSub}\ {\isacharparenleft}{\kern0pt}\isactrlbold S\ \isabound{x}{\isacharparenright}{\kern0pt}\ \isavar{n}\ \isactrlbold {\isacharequal}{\kern0pt}\ \isactrlbold {\isadigit{0}}{\isacharparenright}{\kern0pt}{\isacharsemicolon}{\kern0pt}\ \isavar{ent}\ \isabound{{\isasymDelta}}\ {\isacharparenleft}{\kern0pt}\isactrlbold {\isasymnot}\isaconst{bsub}\ \isabound{x}\ \isavar{Bd}{\isacharparenright}{\kern0pt}{\isasymrbrakk}\ {\isasymLongrightarrow}\ \isavar{ent}\ \isabound{{\isasymDelta}}\ \isavar{c}{\isasymrbrakk}\ {\isasymLongrightarrow}\ \isavar{ent}\ \isavar{{\isasymGamma}}\ \isavar{c}}%
}%
\SNIP{Hybrids-Paper-Statements:thm:gfold-step+1-0}{%
\isakeywordONE{thm}\isamarkupfalse%
\ gfold{\isacharunderscore}{\kern0pt}step%
\isanewline%
}%
\SNIP{Hybrids-Paper-Statements:thm:gfold-step+1-1}{%
\isa{{\isasymlbrakk}\isaconst{gcalc{\isacharunderscore}{\kern0pt}sig{\isacharunderscore}{\kern0pt}beta}\ \isavar{W}\ \isavar{HS}\ \isavar{ent}{\isacharsemicolon}{\kern0pt}\ \isaconst{Syntax{\isacharunderscore}{\kern0pt}Term{\isachardot}{\kern0pt}closed}\ \isavar{NT}{\isacharsemicolon}{\kern0pt}\ \isavar{W}\ \isavar{NT}{\isacharsemicolon}{\kern0pt}\ \isaconst{wfcW}\ \isavar{W}\ \isavar{{\isasymDelta}}{\isacharsemicolon}{\kern0pt}\ \isaconst{wft}\ \isavar{x}{\isacharsemicolon}{\kern0pt}\ \isavar{ent}\ \isavar{{\isasymDelta}}\ {\isacharparenleft}{\kern0pt}\isavar{x}\ \isactrlbold N{\isacharparenright}{\kern0pt}{\isacharsemicolon}{\kern0pt}\ \isavar{ent}\ \isavar{{\isasymDelta}}\ {\isacharparenleft}{\kern0pt}\isaconst{rga{\isachardot}{\kern0pt}gfold{\isacharunderscore}{\kern0pt}acc}\ {\isacharparenleft}{\kern0pt}\isaconst{rga{\isachardot}{\kern0pt}ndFoldM}\ \isavar{Dt}\ \isavar{NT}{\isacharparenright}{\kern0pt}\ \isavar{x}{\isacharparenright}{\kern0pt}{\isacharsemicolon}{\kern0pt}\ {\isasymAnd}\isabound{{\isasymDelta}{\isacharprime}{\kern0pt}}\ \isabound{k}{\isachardot}{\kern0pt}\ {\isasymlbrakk}\isaconst{wfcW}\ \isavar{W}\ \isabound{{\isasymDelta}{\isacharprime}{\kern0pt}}{\isacharsemicolon}{\kern0pt}\ {\isasymAnd}\isabound{{\isasymphi}}{\isachardot}{\kern0pt}\ \isavar{ent}\ \isavar{{\isasymDelta}}\ \isabound{{\isasymphi}}\ {\isasymLongrightarrow}\ \isavar{ent}\ \isabound{{\isasymDelta}{\isacharprime}{\kern0pt}}\ \isabound{{\isasymphi}}{\isacharsemicolon}{\kern0pt}\ \isaconst{wft}\ \isabound{k}{\isacharsemicolon}{\kern0pt}\ \isavar{ent}\ \isabound{{\isasymDelta}{\isacharprime}{\kern0pt}}\ {\isacharparenleft}{\kern0pt}\isabound{k}\ \isactrlbold N{\isacharparenright}{\kern0pt}{\isacharsemicolon}{\kern0pt}\ \isavar{ent}\ \isabound{{\isasymDelta}{\isacharprime}{\kern0pt}}\ {\isacharparenleft}{\kern0pt}\isaconst{rga{\isachardot}{\kern0pt}cmp}\ \isavar{Dt}\ \isactrlbold {\isasymcdot}\ \isaconst{rga{\isachardot}{\kern0pt}cpPair}\ {\isacharparenleft}{\kern0pt}\isaconst{rga{\isachardot}{\kern0pt}cpSnd}\ \isabound{k}{\isacharparenright}{\kern0pt}\ {\isacharparenleft}{\kern0pt}\isaconst{rga{\isachardot}{\kern0pt}cpFst}\ {\isacharparenleft}{\kern0pt}\isaconst{rga{\isachardot}{\kern0pt}cpFst}\ \isabound{k}{\isacharparenright}{\kern0pt}{\isacharparenright}{\kern0pt}\ \isactrlbold {\isasymcdot}\ \isaconst{rga{\isachardot}{\kern0pt}cpSnd}\ {\isacharparenleft}{\kern0pt}\isaconst{rga{\isachardot}{\kern0pt}cpFst}\ \isabound{k}{\isacharparenright}{\kern0pt}\ \isactrlbold {\isasymnoteq}\ \isactrlbold {\isadigit{0}}{\isacharparenright}{\kern0pt}{\isacharsemicolon}{\kern0pt}\ \isavar{ent}\ \isabound{{\isasymDelta}{\isacharprime}{\kern0pt}}\ {\isacharparenleft}{\kern0pt}\isaconst{rga{\isachardot}{\kern0pt}ndAllT}\ \isavar{NT}\ {\isacharparenleft}{\kern0pt}\isaconst{rga{\isachardot}{\kern0pt}cpSnd}\ \isabound{k}{\isacharparenright}{\kern0pt}{\isacharparenright}{\kern0pt}{\isacharsemicolon}{\kern0pt}\ \isavar{ent}\ \isabound{{\isasymDelta}{\isacharprime}{\kern0pt}}\ {\isacharparenleft}{\kern0pt}\isaconst{rga{\isachardot}{\kern0pt}cmp}\ {\isacharparenleft}{\kern0pt}\isaconst{rga{\isachardot}{\kern0pt}validChkD}\ \isavar{Dt}{\isacharparenright}{\kern0pt}\ \isactrlbold {\isasymcdot}\ {\isacharparenleft}{\kern0pt}\isactrlbold S\ \isabound{k}{\isacharparenright}{\kern0pt}\ \isactrlbold {\isasymcdot}\ {\isacharparenleft}{\kern0pt}\isactrlbold S\ \isabound{k}{\isacharparenright}{\kern0pt}\ \isactrlbold {\isacharequal}{\kern0pt}\ \isactrlbold n\isaconst{Suc}\ {\isadigit{0}}{\isacharparenright}{\kern0pt}{\isasymrbrakk}\ {\isasymLongrightarrow}\ \isavar{ent}\ \isabound{{\isasymDelta}{\isacharprime}{\kern0pt}}\ {\isacharparenleft}{\kern0pt}\isavar{NT}\ \isactrlbold {\isasymcdot}\ \isaconst{rga{\isachardot}{\kern0pt}cpFst}\ \isabound{k}{\isacharparenright}{\kern0pt}{\isasymrbrakk}\ {\isasymLongrightarrow}\ \isavar{ent}\ \isavar{{\isasymDelta}}\ {\isacharparenleft}{\kern0pt}\isaconst{rga{\isachardot}{\kern0pt}ndFoldM}\ \isavar{Dt}\ \isavar{NT}\ \isactrlbold {\isasymcdot}\ \isavar{x}{\isacharparenright}{\kern0pt}}%
}%
\SNIP{Hybrids-Paper-Statements:thm:gfold-wpI-all+1-0}{%
\isakeywordONE{thm}\isamarkupfalse%
\ gfold{\isacharunderscore}{\kern0pt}wpI{\isacharunderscore}{\kern0pt}all%
\isanewline%
}%
\SNIP{Hybrids-Paper-Statements:thm:gfold-wpI-all+1-1}{%
\isa{{\isasymlbrakk}\isaconst{gcalc{\isacharunderscore}{\kern0pt}sig{\isacharunderscore}{\kern0pt}beta}\ \isavar{W}\ \isavar{HS}\ \isavar{ent}{\isacharsemicolon}{\kern0pt}\ \isaconst{wfcW}\ \isavar{W}\ \isavar{{\isasymGamma}}{\isacharsemicolon}{\kern0pt}\ {\isasymAnd}\isabound{{\isasymDelta}}\ \isabound{j}{\isachardot}{\kern0pt}\ {\isasymlbrakk}\isaconst{wfcW}\ \isavar{W}\ \isabound{{\isasymDelta}}{\isacharsemicolon}{\kern0pt}\ {\isasymAnd}\isabound{{\isasymphi}}{\isachardot}{\kern0pt}\ \isavar{ent}\ \isavar{{\isasymGamma}}\ \isabound{{\isasymphi}}\ {\isasymLongrightarrow}\ \isavar{ent}\ \isabound{{\isasymDelta}}\ \isabound{{\isasymphi}}{\isacharsemicolon}{\kern0pt}\ \isaconst{wft}\ \isabound{j}{\isacharsemicolon}{\kern0pt}\ \isavar{ent}\ \isabound{{\isasymDelta}}\ {\isacharparenleft}{\kern0pt}\isabound{j}\ \isactrlbold N{\isacharparenright}{\kern0pt}{\isasymrbrakk}\ {\isasymLongrightarrow}\ \isavar{ent}\ \isabound{{\isasymDelta}}\ {\isacharparenleft}{\kern0pt}\isaconst{bsub}\ \isabound{j}\ \isavar{b}{\isacharparenright}{\kern0pt}{\isasymrbrakk}\ {\isasymLongrightarrow}\ \isavar{ent}\ \isavar{{\isasymGamma}}\ {\isacharparenleft}{\kern0pt}\isactrlbold A\ \isactrlbold {\isasymcdot}\ {\isacharparenleft}{\kern0pt}\isactrlbold {\isasymlambda}\isavar{b}{\isacharparenright}{\kern0pt}{\isacharparenright}{\kern0pt}}%
}%
\SNIP{Hybrids-Paper-Statements:thm:ir-allI-open+8-0}{%
\isakeywordONE{thm}\isamarkupfalse%
\ ir{\isacharunderscore}{\kern0pt}allI{\isacharunderscore}{\kern0pt}open%
\isanewline%
}%
\SNIP{Hybrids-Paper-Statements:thm:ir-allI-open+8-1}{%
\isa{{\isasymlbrakk}\isaconst{gcalc{\isacharunderscore}{\kern0pt}sig{\isacharunderscore}{\kern0pt}beta}\ \isavar{W}\ \isavar{HS}\ \isavar{ent}{\isacharsemicolon}{\kern0pt}\ \isavar{ent}\ {\isacharparenleft}{\kern0pt}\isactrlbold v\isactrlsub {\isadigit{0}}\ \isactrlbold N\ {\isasymtriangleright}\ {\isasymupharpoonleft}\isavar{{\isasymGamma}}{\isacharparenright}{\kern0pt}\ \isavar{c}{\isasymrbrakk}\ {\isasymLongrightarrow}\ \isavar{ent}\ \isavar{{\isasymGamma}}\ {\isacharparenleft}{\kern0pt}\isactrlbold A\ \isactrlbold {\isasymcdot}\ {\isacharparenleft}{\kern0pt}\isactrlbold {\isasymlambda}\isavar{c}{\isacharparenright}{\kern0pt}{\isacharparenright}{\kern0pt}}%
}%
\SNIP{Hybrids-Paper-Statements:thm:ir-univE+6-0}{%
\isakeywordONE{thm}\isamarkupfalse%
\ ir{\isacharunderscore}{\kern0pt}univE%
\isanewline%
}%
\SNIP{Hybrids-Paper-Statements:thm:ir-univE+6-1}{%
\isa{{\isasymlbrakk}\isaconst{gcalc{\isacharunderscore}{\kern0pt}sig{\isacharunderscore}{\kern0pt}beta}\ \isavar{W}\ \isavar{HS}\ \isavar{ent}{\isacharsemicolon}{\kern0pt}\ \isavar{ent}\ \isavar{{\isasymGamma}}\ {\isacharparenleft}{\kern0pt}\isactrlbold A\ \isactrlbold {\isasymcdot}\ {\isacharparenleft}{\kern0pt}\isactrlbold {\isasymlambda}\isavar{b}{\isacharparenright}{\kern0pt}{\isacharparenright}{\kern0pt}{\isacharsemicolon}{\kern0pt}\ \isavar{ent}\ \isavar{{\isasymGamma}}\ {\isacharparenleft}{\kern0pt}\isavar{j}\ \isactrlbold N{\isacharparenright}{\kern0pt}{\isasymrbrakk}\ {\isasymLongrightarrow}\ \isavar{ent}\ \isavar{{\isasymGamma}}\ {\isacharparenleft}{\kern0pt}\isaconst{bsub}\ \isavar{j}\ \isavar{b}{\isacharparenright}{\kern0pt}}%
}%
\SNIP{Hybrids-Paper-Statements:thm:rp-allI+6-0}{%
\isakeywordONE{thm}\isamarkupfalse%
\ rp{\isacharunderscore}{\kern0pt}allI%
\isanewline%
}%
\SNIP{Hybrids-Paper-Statements:thm:rp-allI+6-1}{%
\isa{{\isasymlbrakk}\isaconst{gcalc{\isacharunderscore}{\kern0pt}sig{\isacharunderscore}{\kern0pt}beta}\ \isavar{W}\ \isavar{HS}\ \isavar{ent}{\isacharsemicolon}{\kern0pt}\ \isaconst{wfcW}\ \isavar{W}\ \isavar{{\isasymDelta}}{\isacharsemicolon}{\kern0pt}\ {\isasymAnd}\isabound{j}{\isachardot}{\kern0pt}\ {\isasymnot}\ \isaconst{free}\ \isabound{j}\ \isavar{{\isasymDelta}}\ {\isasymLongrightarrow}\ \isavar{ent}\ {\isacharparenleft}{\kern0pt}\isaconst{trmVar}\ \isabound{j}\ \isactrlbold N\ {\isasymtriangleright}\ \isavar{{\isasymDelta}}{\isacharparenright}{\kern0pt}\ {\isacharparenleft}{\kern0pt}\isaconst{bsub}\ {\isacharparenleft}{\kern0pt}\isaconst{trmVar}\ \isabound{j}{\isacharparenright}{\kern0pt}\ \isavar{b}{\isacharparenright}{\kern0pt}{\isasymrbrakk}\ {\isasymLongrightarrow}\ \isavar{ent}\ \isavar{{\isasymDelta}}\ {\isacharparenleft}{\kern0pt}\isactrlbold A\ \isactrlbold {\isasymcdot}\ {\isacharparenleft}{\kern0pt}\isactrlbold {\isasymlambda}\isavar{b}{\isacharparenright}{\kern0pt}{\isacharparenright}{\kern0pt}}%
}%
\SNIP{Hybrids-Paper-Statements:thm:wpI-all+6-0}{%
\isakeywordONE{thm}\isamarkupfalse%
\ wpI{\isacharunderscore}{\kern0pt}all%
\isanewline%
}%
\SNIP{Hybrids-Paper-Statements:thm:wpI-all+6-1}{%
\isa{{\isasymlbrakk}\isaconst{gcalc{\isacharunderscore}{\kern0pt}sig{\isacharunderscore}{\kern0pt}beta}\ \isavar{W}\ \isavar{HS}\ \isavar{ent}{\isacharsemicolon}{\kern0pt}\ \isaconst{wfcW}\ \isavar{W}\ \isavar{{\isasymGamma}}{\isacharsemicolon}{\kern0pt}\ {\isasymAnd}\isabound{{\isasymDelta}}\ \isabound{j}{\isachardot}{\kern0pt}\ {\isasymlbrakk}\isaconst{wfcW}\ \isavar{W}\ \isabound{{\isasymDelta}}{\isacharsemicolon}{\kern0pt}\ {\isasymAnd}\isabound{{\isasymphi}}{\isachardot}{\kern0pt}\ \isavar{ent}\ \isavar{{\isasymGamma}}\ \isabound{{\isasymphi}}\ {\isasymLongrightarrow}\ \isavar{ent}\ \isabound{{\isasymDelta}}\ \isabound{{\isasymphi}}{\isacharsemicolon}{\kern0pt}\ \isavar{ent}\ \isabound{{\isasymDelta}}\ {\isacharparenleft}{\kern0pt}\isabound{j}\ \isactrlbold N{\isacharparenright}{\kern0pt}{\isasymrbrakk}\ {\isasymLongrightarrow}\ \isavar{ent}\ \isabound{{\isasymDelta}}\ {\isacharparenleft}{\kern0pt}\isaconst{bsub}\ \isabound{j}\ \isavar{b}{\isacharparenright}{\kern0pt}{\isasymrbrakk}\ {\isasymLongrightarrow}\ \isavar{ent}\ \isavar{{\isasymGamma}}\ {\isacharparenleft}{\kern0pt}\isactrlbold A\ \isactrlbold {\isasymcdot}\ {\isacharparenleft}{\kern0pt}\isactrlbold {\isasymlambda}\isavar{b}{\isacharparenright}{\kern0pt}{\isacharparenright}{\kern0pt}}%
}%
\SNIP{Hybrids-Paper-Statements:context:gfold-calc+1-0}{%
\isakeywordONE{context}\isamarkupfalse%
\ gfold{\isacharunderscore}{\kern0pt}calc%
}%
\SNIP{Hybrids-Paper-Statements:thm:gfold-con+1-0}{%
\isakeywordONE{thm}\isamarkupfalse%
\ gfold{\isacharunderscore}{\kern0pt}con%
\isanewline%
}%
\SNIP{Hybrids-Paper-Statements:thm:gfold-con+1-1}{%
\isa{{\isasymlbrakk}\isaconst{gfold{\isacharunderscore}{\kern0pt}calc}\ \isavar{W}\ \isavar{HS}\ \isavar{ent}{\isacharsemicolon}{\kern0pt}\ \isaconst{Syntax{\isacharunderscore}{\kern0pt}Term{\isachardot}{\kern0pt}closed}\ \isavar{NT}{\isacharsemicolon}{\kern0pt}\ \isavar{W}\ \isavar{NT}{\isacharsemicolon}{\kern0pt}\ \isaconst{wfcW}\ \isavar{W}\ \isavar{Gk}{\isacharsemicolon}{\kern0pt}\ {\isasymAnd}\isabound{{\isasymphi}}{\isachardot}{\kern0pt}\ \isabound{{\isasymphi}}\ {\isacharbar}{\kern0pt}{\isasymin}{\isacharbar}{\kern0pt}\ \isavar{Gk}\ {\isasymLongrightarrow}\ \isaconst{Syntax{\isacharunderscore}{\kern0pt}Term{\isachardot}{\kern0pt}closed}\ \isabound{{\isasymphi}}{\isacharsemicolon}{\kern0pt}\ {\isasymAnd}\isabound{E}{\isachardot}{\kern0pt}\ \isabound{E}\ {\isasymin}\ \isaconst{set}\ \isavar{Es}\ {\isasymLongrightarrow}\ {\isasymforall}\isabound{{\isasymDelta}}\ \isabound{k}{\isachardot}{\kern0pt}\ \isaconst{wfcW}\ \isavar{W}\ \isabound{{\isasymDelta}}\ {\isasymlongrightarrow}\ {\isacharparenleft}{\kern0pt}{\isasymforall}\isabound{{\isasymphi}}{\isachardot}{\kern0pt}\ \isavar{ent}\ \isavar{Gk}\ \isabound{{\isasymphi}}\ {\isasymlongrightarrow}\ \isavar{ent}\ \isabound{{\isasymDelta}}\ \isabound{{\isasymphi}}{\isacharparenright}{\kern0pt}\ {\isasymlongrightarrow}\ \isaconst{wft}\ \isabound{k}\ {\isasymlongrightarrow}\ \isavar{ent}\ \isabound{{\isasymDelta}}\ {\isacharparenleft}{\kern0pt}\isabound{k}\ \isactrlbold N{\isacharparenright}{\kern0pt}\ {\isasymlongrightarrow}\ \isavar{ent}\ \isabound{{\isasymDelta}}\ {\isacharparenleft}{\kern0pt}\isaconst{rga{\isachardot}{\kern0pt}cmp}\ \isabound{E}\ \isactrlbold {\isasymcdot}\ \isaconst{rga{\isachardot}{\kern0pt}cpPair}\ {\isacharparenleft}{\kern0pt}\isaconst{rga{\isachardot}{\kern0pt}cpSnd}\ \isabound{k}{\isacharparenright}{\kern0pt}\ {\isacharparenleft}{\kern0pt}\isaconst{rga{\isachardot}{\kern0pt}cpFst}\ {\isacharparenleft}{\kern0pt}\isaconst{rga{\isachardot}{\kern0pt}cpFst}\ \isabound{k}{\isacharparenright}{\kern0pt}{\isacharparenright}{\kern0pt}\ \isactrlbold {\isasymcdot}\ \isaconst{rga{\isachardot}{\kern0pt}cpSnd}\ {\isacharparenleft}{\kern0pt}\isaconst{rga{\isachardot}{\kern0pt}cpFst}\ \isabound{k}{\isacharparenright}{\kern0pt}\ \isactrlbold {\isasymnoteq}\ \isactrlbold {\isadigit{0}}{\isacharparenright}{\kern0pt}\ {\isasymlongrightarrow}\ \isavar{ent}\ \isabound{{\isasymDelta}}\ {\isacharparenleft}{\kern0pt}\isaconst{rga{\isachardot}{\kern0pt}ndAllT}\ \isavar{NT}\ {\isacharparenleft}{\kern0pt}\isaconst{rga{\isachardot}{\kern0pt}cpSnd}\ \isabound{k}{\isacharparenright}{\kern0pt}{\isacharparenright}{\kern0pt}\ {\isasymlongrightarrow}\ \isavar{ent}\ \isabound{{\isasymDelta}}\ {\isacharparenleft}{\kern0pt}\isaconst{rga{\isachardot}{\kern0pt}cmp}\ {\isacharparenleft}{\kern0pt}\isaconst{rga{\isachardot}{\kern0pt}validChkD}\ {\isacharparenleft}{\kern0pt}\isaconst{rga{\isachardot}{\kern0pt}drvChkIdxG}\ \isavar{Es}{\isacharparenright}{\kern0pt}{\isacharparenright}{\kern0pt}\ \isactrlbold {\isasymcdot}\ {\isacharparenleft}{\kern0pt}\isactrlbold S\ \isabound{k}{\isacharparenright}{\kern0pt}\ \isactrlbold {\isasymcdot}\ {\isacharparenleft}{\kern0pt}\isactrlbold S\ \isabound{k}{\isacharparenright}{\kern0pt}\ \isactrlbold {\isacharequal}{\kern0pt}\ \isactrlbold n\isaconst{Suc}\ {\isadigit{0}}{\isacharparenright}{\kern0pt}\ {\isasymlongrightarrow}\ \isavar{ent}\ \isabound{{\isasymDelta}}\ {\isacharparenleft}{\kern0pt}\isavar{NT}\ \isactrlbold {\isasymcdot}\ \isaconst{rga{\isachardot}{\kern0pt}cpFst}\ \isabound{k}{\isacharparenright}{\kern0pt}{\isacharsemicolon}{\kern0pt}\ \isaconst{Syntax{\isacharunderscore}{\kern0pt}Term{\isachardot}{\kern0pt}closed}\ \isavar{bad}{\isacharsemicolon}{\kern0pt}\ \isaconst{wft}\ \isavar{bad}{\isacharsemicolon}{\kern0pt}\ \isavar{ent}\ {\isasymemptyset}\ {\isacharparenleft}{\kern0pt}\isavar{bad}\ \isactrlbold N{\isacharparenright}{\kern0pt}{\isacharsemicolon}{\kern0pt}\ {\isasymAnd}\isabound{{\isasymTheta}}\ \isabound{j}{\isachardot}{\kern0pt}\ {\isasymlbrakk}\isaconst{wfcW}\ \isavar{W}\ \isabound{{\isasymTheta}}{\isacharsemicolon}{\kern0pt}\ {\isasymAnd}\isabound{{\isasymphi}}{\isachardot}{\kern0pt}\ \isavar{ent}\ \isavar{Gk}\ \isabound{{\isasymphi}}\ {\isasymLongrightarrow}\ \isavar{ent}\ \isabound{{\isasymTheta}}\ \isabound{{\isasymphi}}{\isacharsemicolon}{\kern0pt}\ \isaconst{wft}\ \isabound{j}{\isacharsemicolon}{\kern0pt}\ \isavar{ent}\ \isabound{{\isasymTheta}}\ {\isacharparenleft}{\kern0pt}\isabound{j}\ \isactrlbold N{\isacharparenright}{\kern0pt}{\isacharsemicolon}{\kern0pt}\ \isavar{ent}\ \isabound{{\isasymTheta}}\ {\isacharparenleft}{\kern0pt}\isaconst{rga{\isachardot}{\kern0pt}cmp}\ \isaconst{rga{\isachardot}{\kern0pt}length{\isacharunderscore}{\kern0pt}encIdx}\ \isactrlbold {\isasymcdot}\ \isaconst{rga{\isachardot}{\kern0pt}cpFst}\ \isabound{j}\ \isactrlbold {\isasymcdot}\ \isaconst{rga{\isachardot}{\kern0pt}cpFst}\ \isabound{j}\ \isactrlbold {\isacharequal}{\kern0pt}\ \isactrlbold {\isadigit{0}}{\isacharparenright}{\kern0pt}{\isacharsemicolon}{\kern0pt}\ \isavar{ent}\ \isabound{{\isasymTheta}}\ {\isacharparenleft}{\kern0pt}\isaconst{rga{\isachardot}{\kern0pt}cpSnd}\ \isabound{j}\ \isactrlbold {\isacharequal}{\kern0pt}\ \isavar{bad}{\isacharparenright}{\kern0pt}{\isacharsemicolon}{\kern0pt}\ \isavar{ent}\ \isabound{{\isasymTheta}}\ {\isacharparenleft}{\kern0pt}\isavar{NT}\ \isactrlbold {\isasymcdot}\ \isabound{j}{\isacharparenright}{\kern0pt}{\isasymrbrakk}\ {\isasymLongrightarrow}\ \isavar{ent}\ \isabound{{\isasymTheta}}\ {\isacharparenleft}{\kern0pt}\isactrlbold S\ \isactrlbold {\isadigit{0}}\ \isactrlbold {\isacharequal}{\kern0pt}\ \isactrlbold {\isadigit{0}}{\isacharparenright}{\kern0pt}{\isasymrbrakk}\ {\isasymLongrightarrow}\ \isavar{ent}\ \isavar{Gk}\ {\isacharparenleft}{\kern0pt}\isaconst{rga{\isachardot}{\kern0pt}ConOf}\ {\isacharparenleft}{\kern0pt}\isaconst{rga{\isachardot}{\kern0pt}iChkD}\ {\isacharparenleft}{\kern0pt}\isaconst{rga{\isachardot}{\kern0pt}drvChkIdxG}\ \isavar{Es}{\isacharparenright}{\kern0pt}{\isacharparenright}{\kern0pt}\ \isavar{bad}{\isacharparenright}{\kern0pt}}%
}%
\SNIP{Hybrids-Paper-Statements:thm:gfold-cov+1-0}{%
\isakeywordONE{thm}\isamarkupfalse%
\ gfold{\isacharunderscore}{\kern0pt}cov%
\isanewline%
}%
\SNIP{Hybrids-Paper-Statements:thm:gfold-cov+1-1}{%
\isa{{\isasymlbrakk}\isaconst{gfold{\isacharunderscore}{\kern0pt}calc}\ \isavar{W}\ \isavar{HS}\ \isavar{ent}{\isacharsemicolon}{\kern0pt}\ \isaconst{Syntax{\isacharunderscore}{\kern0pt}Term{\isachardot}{\kern0pt}closed}\ \isavar{m}{\isacharsemicolon}{\kern0pt}\ \isavar{W}\ \isavar{m}{\isacharsemicolon}{\kern0pt}\ \isaconst{wfcW}\ \isavar{W}\ \isavar{{\isasymGamma}{\isadigit{0}}{\isachardot}{\kern0pt}{\isadigit{0}}}{\isacharsemicolon}{\kern0pt}\ \isavar{ent}\ \isavar{{\isasymGamma}{\isadigit{0}}{\isachardot}{\kern0pt}{\isadigit{0}}}\ {\isacharparenleft}{\kern0pt}\isavar{a}\ \isactrlbold N{\isacharparenright}{\kern0pt}{\isacharsemicolon}{\kern0pt}\ \isaconst{wft}\ \isavar{a}{\isacharsemicolon}{\kern0pt}\ {\isasymAnd}\isabound{{\isasymDelta}}\ \isabound{x}{\isachardot}{\kern0pt}\ {\isasymlbrakk}\isaconst{wfcW}\ \isavar{W}\ \isabound{{\isasymDelta}}{\isacharsemicolon}{\kern0pt}\ {\isasymAnd}\isabound{{\isasymphi}}{\isachardot}{\kern0pt}\ \isavar{ent}\ \isavar{{\isasymGamma}{\isadigit{0}}{\isachardot}{\kern0pt}{\isadigit{0}}}\ \isabound{{\isasymphi}}\ {\isasymLongrightarrow}\ \isavar{ent}\ \isabound{{\isasymDelta}}\ \isabound{{\isasymphi}}{\isacharsemicolon}{\kern0pt}\ \isaconst{wft}\ \isabound{x}{\isacharsemicolon}{\kern0pt}\ \isavar{ent}\ \isabound{{\isasymDelta}}\ {\isacharparenleft}{\kern0pt}\isabound{x}\ \isactrlbold N{\isacharparenright}{\kern0pt}{\isacharsemicolon}{\kern0pt}\ \isavar{ent}\ \isabound{{\isasymDelta}}\ {\isacharparenleft}{\kern0pt}\isaconst{rga{\isachardot}{\kern0pt}gfold{\isacharunderscore}{\kern0pt}acc}\ \isavar{m}\ \isabound{x}{\isacharparenright}{\kern0pt}{\isasymrbrakk}\ {\isasymLongrightarrow}\ \isavar{ent}\ \isabound{{\isasymDelta}}\ {\isacharparenleft}{\kern0pt}\isavar{m}\ \isactrlbold {\isasymcdot}\ \isabound{x}{\isacharparenright}{\kern0pt}{\isasymrbrakk}\ {\isasymLongrightarrow}\ \isavar{ent}\ \isavar{{\isasymGamma}{\isadigit{0}}{\isachardot}{\kern0pt}{\isadigit{0}}}\ {\isacharparenleft}{\kern0pt}\isavar{m}\ \isactrlbold {\isasymcdot}\ \isavar{a}{\isacharparenright}{\kern0pt}}%
}%
\SNIP{Hybrids-Paper-Statements:thm:gfold-fold+1-0}{%
\isakeywordONE{thm}\isamarkupfalse%
\ gfold{\isacharunderscore}{\kern0pt}fold%
\isanewline%
}%
\SNIP{Hybrids-Paper-Statements:thm:gfold-fold+1-1}{%
\isa{{\isasymlbrakk}\isaconst{gfold{\isacharunderscore}{\kern0pt}calc}\ \isavar{W}\ \isavar{HS}\ \isavar{ent}{\isacharsemicolon}{\kern0pt}\ \isaconst{Syntax{\isacharunderscore}{\kern0pt}Term{\isachardot}{\kern0pt}closed}\ \isavar{NT}{\isacharsemicolon}{\kern0pt}\ \isavar{W}\ \isavar{NT}{\isacharsemicolon}{\kern0pt}\ \isaconst{wfcW}\ \isavar{W}\ \isavar{Gk}{\isacharsemicolon}{\kern0pt}\ {\isasymAnd}\isabound{{\isasymphi}}{\isachardot}{\kern0pt}\ \isabound{{\isasymphi}}\ {\isacharbar}{\kern0pt}{\isasymin}{\isacharbar}{\kern0pt}\ \isavar{Gk}\ {\isasymLongrightarrow}\ \isaconst{Syntax{\isacharunderscore}{\kern0pt}Term{\isachardot}{\kern0pt}closed}\ \isabound{{\isasymphi}}{\isacharsemicolon}{\kern0pt}\ {\isasymforall}\isabound{{\isasymDelta}}\ \isabound{k}{\isachardot}{\kern0pt}\ \isaconst{wfcW}\ \isavar{W}\ \isabound{{\isasymDelta}}\ {\isasymlongrightarrow}\ {\isacharparenleft}{\kern0pt}{\isasymforall}\isabound{{\isasymphi}}{\isachardot}{\kern0pt}\ \isavar{ent}\ \isavar{Gk}\ \isabound{{\isasymphi}}\ {\isasymlongrightarrow}\ \isavar{ent}\ \isabound{{\isasymDelta}}\ \isabound{{\isasymphi}}{\isacharparenright}{\kern0pt}\ {\isasymlongrightarrow}\ \isaconst{wft}\ \isabound{k}\ {\isasymlongrightarrow}\ \isavar{ent}\ \isabound{{\isasymDelta}}\ {\isacharparenleft}{\kern0pt}\isabound{k}\ \isactrlbold N{\isacharparenright}{\kern0pt}\ {\isasymlongrightarrow}\ \isavar{ent}\ \isabound{{\isasymDelta}}\ {\isacharparenleft}{\kern0pt}\isaconst{rga{\isachardot}{\kern0pt}cmp}\ \isavar{Dt}\ \isactrlbold {\isasymcdot}\ \isaconst{rga{\isachardot}{\kern0pt}cpPair}\ {\isacharparenleft}{\kern0pt}\isaconst{rga{\isachardot}{\kern0pt}cpSnd}\ \isabound{k}{\isacharparenright}{\kern0pt}\ {\isacharparenleft}{\kern0pt}\isaconst{rga{\isachardot}{\kern0pt}cpFst}\ {\isacharparenleft}{\kern0pt}\isaconst{rga{\isachardot}{\kern0pt}cpFst}\ \isabound{k}{\isacharparenright}{\kern0pt}{\isacharparenright}{\kern0pt}\ \isactrlbold {\isasymcdot}\ \isaconst{rga{\isachardot}{\kern0pt}cpSnd}\ {\isacharparenleft}{\kern0pt}\isaconst{rga{\isachardot}{\kern0pt}cpFst}\ \isabound{k}{\isacharparenright}{\kern0pt}\ \isactrlbold {\isasymnoteq}\ \isactrlbold {\isadigit{0}}{\isacharparenright}{\kern0pt}\ {\isasymlongrightarrow}\ \isavar{ent}\ \isabound{{\isasymDelta}}\ {\isacharparenleft}{\kern0pt}\isaconst{rga{\isachardot}{\kern0pt}ndAllT}\ \isavar{NT}\ {\isacharparenleft}{\kern0pt}\isaconst{rga{\isachardot}{\kern0pt}cpSnd}\ \isabound{k}{\isacharparenright}{\kern0pt}{\isacharparenright}{\kern0pt}\ {\isasymlongrightarrow}\ \isavar{ent}\ \isabound{{\isasymDelta}}\ {\isacharparenleft}{\kern0pt}\isaconst{rga{\isachardot}{\kern0pt}cmp}\ {\isacharparenleft}{\kern0pt}\isaconst{rga{\isachardot}{\kern0pt}validChkD}\ \isavar{Dt}{\isacharparenright}{\kern0pt}\ \isactrlbold {\isasymcdot}\ {\isacharparenleft}{\kern0pt}\isactrlbold S\ \isabound{k}{\isacharparenright}{\kern0pt}\ \isactrlbold {\isasymcdot}\ {\isacharparenleft}{\kern0pt}\isactrlbold S\ \isabound{k}{\isacharparenright}{\kern0pt}\ \isactrlbold {\isacharequal}{\kern0pt}\ \isactrlbold n\isaconst{Suc}\ {\isadigit{0}}{\isacharparenright}{\kern0pt}\ {\isasymlongrightarrow}\ \isavar{ent}\ \isabound{{\isasymDelta}}\ {\isacharparenleft}{\kern0pt}\isavar{NT}\ \isactrlbold {\isasymcdot}\ \isaconst{rga{\isachardot}{\kern0pt}cpFst}\ \isabound{k}{\isacharparenright}{\kern0pt}{\isasymrbrakk}\ {\isasymLongrightarrow}\ \isavar{ent}\ \isavar{Gk}\ {\isacharparenleft}{\kern0pt}\isactrlbold A\ \isactrlbold {\isasymcdot}\ \isaconst{rga{\isachardot}{\kern0pt}ndFoldM}\ \isavar{Dt}\ \isavar{NT}{\isacharparenright}{\kern0pt}}%
}%
\SNIP{Hybrids-Paper-Statements:context:gi+1-0}{%
\isakeywordONE{context}\isamarkupfalse%
\ gi%
}%
\SNIP{Hybrids-Paper-Statements:thm:gi-contra+1-0}{%
\isakeywordONE{thm}\isamarkupfalse%
\ gi{\isacharunderscore}{\kern0pt}contra%
\isanewline%
}%
\SNIP{Hybrids-Paper-Statements:thm:gi-contra+1-1}{%
\isa{{\isasymlbrakk}{\isasymemptyset}\ {\isasymturnstile}\ \isavar{a}{\isacharsemicolon}{\kern0pt}\ {\isasymemptyset}\ {\isasymturnstile}\ \isactrlbold {\isasymnot}\isavar{a}{\isasymrbrakk}\ {\isasymLongrightarrow}\ \isaconst{False}}%
}%
\SNIP{Hybrids-Paper-Statements:thm:gi-halting-undecided+1-0}{%
\isakeywordONE{thm}\isamarkupfalse%
\ gi{\isacharunderscore}{\kern0pt}halting{\isacharunderscore}{\kern0pt}undecided%
\isanewline%
}%
\SNIP{Hybrids-Paper-Statements:thm:gi-halting-undecided+1-1}{%
\isa{{\isasymexists}\isabound{x}{\isachardot}{\kern0pt}\ \isabound{x}\ {\isasymin}\ {\isacharminus}{\kern0pt}\ \isaconst{diagK}\ {\isasymand}\ {\isasymnot}\ {\isasymemptyset}\ {\isasymturnstile}\ \isactrlbold A\ \isactrlbold {\isasymcdot}\ \isaconst{rga{\isachardot}{\kern0pt}ofam}\ \isabound{x}\ \isactrlbold B}%
}%
\SNIP{Hybrids-Paper-Statements:thm:gi-ouniv-sound+1-0}{%
\isakeywordONE{thm}\isamarkupfalse%
\ gi{\isacharunderscore}{\kern0pt}ouniv{\isacharunderscore}{\kern0pt}sound%
\isanewline%
}%
\SNIP{Hybrids-Paper-Statements:thm:gi-ouniv-sound+1-1}{%
\isa{{\isasymemptyset}\ {\isasymturnstile}\ \isaconst{rga{\isachardot}{\kern0pt}ouniv}\ \isavar{x}\ {\isasymLongrightarrow}\ \isavar{x}\ {\isasymin}\ {\isacharminus}{\kern0pt}\ \isaconst{diagK}}%
}%
\SNIP{Hybrids-Paper-Statements:thm:pg-iga-embed+1-0}{%
\isakeywordONE{thm}\isamarkupfalse%
\ pg{\isacharunderscore}{\kern0pt}iga{\isacharunderscore}{\kern0pt}embed%
\isanewline%
}%
\SNIP{Hybrids-Paper-Statements:thm:pg-iga-embed+1-1}{%
\isa{\isaconst{prf{\isacharunderscore}{\kern0pt}derives{\isachardot}{\kern0pt}entails}\ \isaconst{rga{\isachardot}{\kern0pt}derives}\ \isavar{H}\ \isavar{c}\ {\isasymLongrightarrow}\ \isavar{H}\ {\isasymturnstile}\ \isavar{c}}%
}%
\SNIP{Hybrids-Paper-Statements:thm:ir-allE+12-0}{%
\isakeywordONE{thm}\isamarkupfalse%
\ ir{\isacharunderscore}{\kern0pt}allE%
\isanewline%
}%
\SNIP{Hybrids-Paper-Statements:thm:ir-allE+12-1}{%
\isa{{\isasymlbrakk}\isavar{{\isasymGamma}}\ {\isasymturnstile}\ \isactrlbold A\ \isactrlbold {\isasymcdot}\ \isavar{f}{\isacharsemicolon}{\kern0pt}\ \isavar{{\isasymGamma}}\ {\isasymturnstile}\ \isavar{a}\ \isactrlbold N{\isasymrbrakk}\ {\isasymLongrightarrow}\ \isavar{{\isasymGamma}}\ {\isasymturnstile}\ \isavar{f}\ \isactrlbold {\isasymcdot}\ \isavar{a}}%
}%
\SNIP{Hybrids-Paper-Statements:thm:ir-allI+12-0}{%
\isakeywordONE{thm}\isamarkupfalse%
\ ir{\isacharunderscore}{\kern0pt}allI%
\isanewline%
}%
\SNIP{Hybrids-Paper-Statements:thm:ir-allI+12-1}{%
\isa{\isactrlbold v\isactrlsub {\isadigit{0}}\ \isactrlbold N\ {\isasymtriangleright}\ {\isasymupharpoonleft}\isavar{{\isasymGamma}}\ {\isasymturnstile}\ {\isacharparenleft}{\kern0pt}{\isasymupharpoonleft}\isavar{f}{\isacharparenright}{\kern0pt}\ \isactrlbold {\isasymcdot}\ \isactrlbold v\isactrlsub {\isadigit{0}}\ {\isasymLongrightarrow}\ \isavar{{\isasymGamma}}\ {\isasymturnstile}\ \isactrlbold A\ \isactrlbold {\isasymcdot}\ \isavar{f}}%
}%
\SNIP{Hybrids-Paper-Statements:thm:ir-allI-open+9-0}{%
\isakeywordONE{thm}\isamarkupfalse%
\ ir{\isacharunderscore}{\kern0pt}allI{\isacharunderscore}{\kern0pt}open%
\isanewline%
}%
\SNIP{Hybrids-Paper-Statements:thm:ir-allI-open+9-1}{%
\isa{\isactrlbold v\isactrlsub {\isadigit{0}}\ \isactrlbold N\ {\isasymtriangleright}\ {\isasymupharpoonleft}\isavar{{\isasymGamma}}\ {\isasymturnstile}\ \isavar{c}\ {\isasymLongrightarrow}\ \isavar{{\isasymGamma}}\ {\isasymturnstile}\ \isactrlbold A\ \isactrlbold {\isasymcdot}\ {\isacharparenleft}{\kern0pt}\isactrlbold {\isasymlambda}\isavar{c}{\isacharparenright}{\kern0pt}}%
}%
\SNIP{Hybrids-Paper-Statements:thm:ir-conv+9-0}{%
\isakeywordONE{thm}\isamarkupfalse%
\ ir{\isacharunderscore}{\kern0pt}conv%
\isanewline%
}%
\SNIP{Hybrids-Paper-Statements:thm:ir-conv+9-1}{%
\isa{{\isasymlbrakk}\isavar{{\isasymGamma}}\ {\isasymturnstile}\ \isavar{c{\isacharprime}{\kern0pt}}{\isacharsemicolon}{\kern0pt}\ \isaconst{hstep}\ \isavar{c}\ \isavar{c{\isacharprime}{\kern0pt}}{\isasymrbrakk}\ {\isasymLongrightarrow}\ \isavar{{\isasymGamma}}\ {\isasymturnstile}\ \isavar{c}}%
}%
\SNIP{Hybrids-Paper-Statements:thm:ir-convE+9-0}{%
\isakeywordONE{thm}\isamarkupfalse%
\ ir{\isacharunderscore}{\kern0pt}convE%
\isanewline%
}%
\SNIP{Hybrids-Paper-Statements:thm:ir-convE+9-1}{%
\isa{{\isasymlbrakk}\isavar{{\isasymGamma}}\ {\isasymturnstile}\ \isavar{c}{\isacharsemicolon}{\kern0pt}\ \isaconst{hstep}\ \isavar{c}\ \isavar{c{\isacharprime}{\kern0pt}}{\isasymrbrakk}\ {\isasymLongrightarrow}\ \isavar{{\isasymGamma}}\ {\isasymturnstile}\ \isavar{c{\isacharprime}{\kern0pt}}}%
}%
\SNIP{Hybrids-Paper-Statements:thm:ir-cut+10-0}{%
\isakeywordONE{thm}\isamarkupfalse%
\ ir{\isacharunderscore}{\kern0pt}cut%
\isanewline%
}%
\SNIP{Hybrids-Paper-Statements:thm:ir-cut+10-1}{%
\isa{{\isasymlbrakk}\isavar{{\isasymGamma}}\ {\isasymturnstile}\ \isavar{a}{\isacharsemicolon}{\kern0pt}\ \isavar{a}\ {\isasymtriangleright}\ \isavar{{\isasymGamma}}\ {\isasymturnstile}\ \isavar{c}{\isasymrbrakk}\ {\isasymLongrightarrow}\ \isavar{{\isasymGamma}}\ {\isasymturnstile}\ \isavar{c}}%
}%
\SNIP{Hybrids-Paper-Statements:thm:ir-disjE1+10-0}{%
\isakeywordONE{thm}\isamarkupfalse%
\ ir{\isacharunderscore}{\kern0pt}disjE{\isadigit{1}}%
\isanewline%
}%
\SNIP{Hybrids-Paper-Statements:thm:ir-disjE1+10-1}{%
\isa{{\isasymlbrakk}\isavar{{\isasymGamma}}\ {\isasymturnstile}\ \isavar{a}\ \isactrlbold {\isasymor}\ \isavar{b}{\isacharsemicolon}{\kern0pt}\ \isavar{a}\ {\isasymtriangleright}\ \isavar{{\isasymGamma}}\ {\isasymturnstile}\ \isavar{c}{\isacharsemicolon}{\kern0pt}\ \isavar{b}\ {\isasymtriangleright}\ \isavar{{\isasymGamma}}\ {\isasymturnstile}\ \isavar{c}{\isasymrbrakk}\ {\isasymLongrightarrow}\ \isavar{{\isasymGamma}}\ {\isasymturnstile}\ \isavar{c}}%
}%
\SNIP{Hybrids-Paper-Statements:thm:ir-disjI1+11-0}{%
\isakeywordONE{thm}\isamarkupfalse%
\ ir{\isacharunderscore}{\kern0pt}disjI{\isadigit{1}}%
\isanewline%
}%
\SNIP{Hybrids-Paper-Statements:thm:ir-disjI1+11-1}{%
\isa{{\isasymlbrakk}\isavar{{\isasymGamma}}\ {\isasymturnstile}\ \isavar{a}{\isacharsemicolon}{\kern0pt}\ \isaconst{wft}\ \isavar{b}{\isasymrbrakk}\ {\isasymLongrightarrow}\ \isavar{{\isasymGamma}}\ {\isasymturnstile}\ \isavar{a}\ \isactrlbold {\isasymor}\ \isavar{b}}%
}%
\SNIP{Hybrids-Paper-Statements:thm:ir-disjI2+11-0}{%
\isakeywordONE{thm}\isamarkupfalse%
\ ir{\isacharunderscore}{\kern0pt}disjI{\isadigit{2}}%
\isanewline%
}%
\SNIP{Hybrids-Paper-Statements:thm:ir-disjI2+11-1}{%
\isa{{\isasymlbrakk}\isavar{{\isasymGamma}}\ {\isasymturnstile}\ \isavar{b}{\isacharsemicolon}{\kern0pt}\ \isaconst{wft}\ \isavar{a}{\isasymrbrakk}\ {\isasymLongrightarrow}\ \isavar{{\isasymGamma}}\ {\isasymturnstile}\ \isavar{a}\ \isactrlbold {\isasymor}\ \isavar{b}}%
}%
\SNIP{Hybrids-Paper-Statements:thm:ir-hyp+10-0}{%
\isakeywordONE{thm}\isamarkupfalse%
\ ir{\isacharunderscore}{\kern0pt}hyp%
\isanewline%
}%
\SNIP{Hybrids-Paper-Statements:thm:ir-hyp+10-1}{%
\isa{\isaconst{wft}\ \isavar{c}\ {\isasymLongrightarrow}\ \isavar{c}\ {\isasymtriangleright}\ \isavar{{\isasymGamma}}\ {\isasymturnstile}\ \isavar{c}}%
}%
\SNIP{Hybrids-Paper-Statements:thm:ir-negE+11-0}{%
\isakeywordONE{thm}\isamarkupfalse%
\ ir{\isacharunderscore}{\kern0pt}negE%
\isanewline%
}%
\SNIP{Hybrids-Paper-Statements:thm:ir-negE+11-1}{%
\isa{{\isasymlbrakk}\isavar{{\isasymGamma}}\ {\isasymturnstile}\ \isactrlbold {\isasymnot}\isavar{a}{\isacharsemicolon}{\kern0pt}\ \isavar{{\isasymGamma}}\ {\isasymturnstile}\ \isavar{a}{\isacharsemicolon}{\kern0pt}\ \isaconst{wft}\ \isavar{c}{\isasymrbrakk}\ {\isasymLongrightarrow}\ \isavar{{\isasymGamma}}\ {\isasymturnstile}\ \isavar{c}}%
}%
\SNIP{Hybrids-Paper-Statements:thm:ir-sub1+10-0}{%
\isakeywordONE{thm}\isamarkupfalse%
\ ir{\isacharunderscore}{\kern0pt}sub{\isadigit{1}}%
\isanewline%
}%
\SNIP{Hybrids-Paper-Statements:thm:ir-sub1+10-1}{%
\isa{{\isasymlbrakk}\isavar{{\isasymGamma}}\ {\isasymturnstile}\ \isavar{c}{\isacharsemicolon}{\kern0pt}\ \isaconst{wfc}\ \isavar{{\isasymGamma}}{\isacharsemicolon}{\kern0pt}\ \isaconst{wft}\ \isavar{s}{\isasymrbrakk}\ {\isasymLongrightarrow}\ {\isacharbrackleft}{\kern0pt}\isavar{v}{\isasymZpinj}\isavar{s}{\isacharbrackright}{\kern0pt}\isavar{{\isasymGamma}}\ {\isasymturnstile}\ {\isacharbrackleft}{\kern0pt}\isavar{v}{\isasymZpinj}\isavar{s}{\isacharbrackright}{\kern0pt}\isavar{c}}%
}%
\SNIP{Hybrids-Paper-Statements:thm:ir-subf+10-0}{%
\isakeywordONE{thm}\isamarkupfalse%
\ ir{\isacharunderscore}{\kern0pt}subf%
\isanewline%
}%
\SNIP{Hybrids-Paper-Statements:thm:ir-subf+10-1}{%
\isa{{\isasymlbrakk}\isavar{{\isasymGamma}}\ {\isasymturnstile}\ \isavar{c}{\isacharsemicolon}{\kern0pt}\ \isaconst{wfc}\ \isavar{{\isasymGamma}}{\isacharsemicolon}{\kern0pt}\ {\isasymAnd}\isabound{v}{\isachardot}{\kern0pt}\ \isaconst{wft}\ {\isacharparenleft}{\kern0pt}\isavar{{\isasymsigma}}\ \isabound{v}{\isacharparenright}{\kern0pt}{\isasymrbrakk}\ {\isasymLongrightarrow}\ {\isacharparenleft}{\kern0pt}{\isasymdownharpoonleft}{\isacharparenright}{\kern0pt}\ \isavar{{\isasymsigma}}\ {\isacharbar}{\kern0pt}{\isacharbackquote}{\kern0pt}{\isacharbar}{\kern0pt}\ \isavar{{\isasymGamma}}\ {\isasymturnstile}\ \isavar{{\isasymsigma}}\ {\isasymdownharpoonleft}\ \isavar{c}}%
}%
\SNIP{Hybrids-Paper-Statements:thm:ir-univE+7-0}{%
\isakeywordONE{thm}\isamarkupfalse%
\ ir{\isacharunderscore}{\kern0pt}univE%
\isanewline%
}%
\SNIP{Hybrids-Paper-Statements:thm:ir-univE+7-1}{%
\isa{{\isasymlbrakk}\isavar{{\isasymGamma}}\ {\isasymturnstile}\ \isactrlbold A\ \isactrlbold {\isasymcdot}\ {\isacharparenleft}{\kern0pt}\isactrlbold {\isasymlambda}\isavar{b}{\isacharparenright}{\kern0pt}{\isacharsemicolon}{\kern0pt}\ \isavar{{\isasymGamma}}\ {\isasymturnstile}\ \isavar{j}\ \isactrlbold N{\isasymrbrakk}\ {\isasymLongrightarrow}\ \isavar{{\isasymGamma}}\ {\isasymturnstile}\ \isaconst{bsub}\ \isavar{j}\ \isavar{b}}%
}%
\SNIP{Hybrids-Paper-Statements:thm:ir-weaken0+7-0}{%
\isakeywordONE{thm}\isamarkupfalse%
\ ir{\isacharunderscore}{\kern0pt}weaken{\isadigit{0}}%
\isanewline%
}%
\SNIP{Hybrids-Paper-Statements:thm:ir-weaken0+7-1}{%
\isa{{\isasymemptyset}\ {\isasymturnstile}\ \isavar{c}\ {\isasymLongrightarrow}\ \isavar{{\isasymGamma}}\ {\isasymturnstile}\ \isavar{c}}%
}%
\SNIP{Hybrids-Paper-Statements:thm:omega-sound+3-0}{%
\isakeywordONE{thm}\isamarkupfalse%
\ omega{\isacharunderscore}{\kern0pt}sound%
\isanewline%
}%
\SNIP{Hybrids-Paper-Statements:thm:omega-sound+3-1}{%
\isa{{\isasymlbrakk}\isavar{{\isasymGamma}}\ {\isasymturnstile}\ \isavar{c}{\isacharsemicolon}{\kern0pt}\ \isaconst{wfc}\ \isavar{{\isasymGamma}}{\isacharsemicolon}{\kern0pt}\ {\isasymAnd}\isabound{g}{\isachardot}{\kern0pt}\ \isabound{g}\ {\isacharbar}{\kern0pt}{\isasymin}{\isacharbar}{\kern0pt}\ \isavar{{\isasymGamma}}\ {\isasymLongrightarrow}\ \isaconst{rga{\isachardot}{\kern0pt}omv}\ \isabound{g}\ {\isasymlbrace}\isaconst{True}{\isasymrbrace}{\isasymrbrakk}\ {\isasymLongrightarrow}\ \isaconst{rga{\isachardot}{\kern0pt}omv}\ \isavar{c}\ {\isasymlbrace}\isaconst{True}{\isasymrbrace}}%
}%
\SNIP{Hybrids-Paper-Statements:thm:rp-allI+7-0}{%
\isakeywordONE{thm}\isamarkupfalse%
\ rp{\isacharunderscore}{\kern0pt}allI%
\isanewline%
}%
\SNIP{Hybrids-Paper-Statements:thm:rp-allI+7-1}{%
\isa{{\isasymlbrakk}\isaconst{wfc}\ \isavar{{\isasymDelta}}{\isacharsemicolon}{\kern0pt}\ {\isasymAnd}\isabound{j}{\isachardot}{\kern0pt}\ {\isasymnot}\ \isaconst{free}\ \isabound{j}\ \isavar{{\isasymDelta}}\ {\isasymLongrightarrow}\ \isaconst{trmVar}\ \isabound{j}\ \isactrlbold N\ {\isasymtriangleright}\ \isavar{{\isasymDelta}}\ {\isasymturnstile}\ \isaconst{bsub}\ {\isacharparenleft}{\kern0pt}\isaconst{trmVar}\ \isabound{j}{\isacharparenright}{\kern0pt}\ \isavar{b}{\isasymrbrakk}\ {\isasymLongrightarrow}\ \isavar{{\isasymDelta}}\ {\isasymturnstile}\ \isactrlbold A\ \isactrlbold {\isasymcdot}\ {\isacharparenleft}{\kern0pt}\isactrlbold {\isasymlambda}\isavar{b}{\isacharparenright}{\kern0pt}}%
}%
\SNIP{Hybrids-Paper-Statements:thm:wpI-all+7-0}{%
\isakeywordONE{thm}\isamarkupfalse%
\ wpI{\isacharunderscore}{\kern0pt}all%
\isanewline%
}%
\SNIP{Hybrids-Paper-Statements:thm:wpI-all+7-1}{%
\isa{{\isasymlbrakk}\isaconst{wfc}\ \isavar{{\isasymGamma}}{\isacharsemicolon}{\kern0pt}\ {\isasymAnd}\isabound{{\isasymDelta}}\ \isabound{j}{\isachardot}{\kern0pt}\ {\isasymlbrakk}\isaconst{wfc}\ \isabound{{\isasymDelta}}{\isacharsemicolon}{\kern0pt}\ {\isasymAnd}\isabound{{\isasymphi}}{\isachardot}{\kern0pt}\ \isavar{{\isasymGamma}}\ {\isasymturnstile}\ \isabound{{\isasymphi}}\ {\isasymLongrightarrow}\ \isabound{{\isasymDelta}}\ {\isasymturnstile}\ \isabound{{\isasymphi}}{\isacharsemicolon}{\kern0pt}\ \isabound{{\isasymDelta}}\ {\isasymturnstile}\ \isabound{j}\ \isactrlbold N{\isasymrbrakk}\ {\isasymLongrightarrow}\ \isabound{{\isasymDelta}}\ {\isasymturnstile}\ \isaconst{bsub}\ \isabound{j}\ \isavar{b}{\isasymrbrakk}\ {\isasymLongrightarrow}\ \isavar{{\isasymGamma}}\ {\isasymturnstile}\ \isactrlbold A\ \isactrlbold {\isasymcdot}\ {\isacharparenleft}{\kern0pt}\isactrlbold {\isasymlambda}\isavar{b}{\isacharparenright}{\kern0pt}}%
}%
\SNIP{Hybrids-Paper-Statements:context:gma-host+3-0}{%
\isakeywordONE{context}\isamarkupfalse%
\ gma{\isacharunderscore}{\kern0pt}host%
}%
\SNIP{Hybrids-Paper-Statements:thm:gma-allqTI+1-0}{%
\isakeywordONE{thm}\isamarkupfalse%
\ gma{\isacharunderscore}{\kern0pt}allqTI%
\isanewline%
}%
\SNIP{Hybrids-Paper-Statements:thm:gma-allqTI+1-1}{%
\isa{{\isasymlbrakk}\isaconst{gma{\isacharunderscore}{\kern0pt}host}\ \isavar{ent}{\isacharsemicolon}{\kern0pt}\ \isavar{ent}\ {\isacharparenleft}{\kern0pt}\isactrlbold v\isactrlsub {\isadigit{0}}\ \isactrlbold N\ {\isasymtriangleright}\ {\isasymupharpoonleft}\isavar{{\isasymGamma}}{\isacharparenright}{\kern0pt}\ {\isacharparenleft}{\kern0pt}\isavar{b}\ \isactrlbold B{\isacharparenright}{\kern0pt}{\isasymrbrakk}\ {\isasymLongrightarrow}\ \isavar{ent}\ \isavar{{\isasymGamma}}\ {\isacharparenleft}{\kern0pt}\isaconst{allq}\ \isavar{b}\ \isactrlbold B{\isacharparenright}{\kern0pt}}%
}%
\SNIP{Hybrids-Paper-Statements:thm:gma-closed-El+1-0}{%
\isakeywordONE{thm}\isamarkupfalse%
\ gma{\isacharunderscore}{\kern0pt}closed{\isacharunderscore}{\kern0pt}El%
\isanewline%
}%
\SNIP{Hybrids-Paper-Statements:thm:gma-closed-El+1-1}{%
\isa{{\isasymlbrakk}\isaconst{gma{\isacharunderscore}{\kern0pt}host}\ \isavar{ent}{\isacharsemicolon}{\kern0pt}\ \isaconst{gml{\isacharunderscore}{\kern0pt}der}\ {\isacharparenleft}{\kern0pt}\isaconst{JEl}\ {\isacharbrackleft}{\kern0pt}{\isacharbrackright}{\kern0pt}\ \isavar{c}\ \isavar{A}{\isacharparenright}{\kern0pt}{\isasymrbrakk}\ {\isasymLongrightarrow}\ \isavar{ent}\ {\isasymemptyset}\ {\isacharparenleft}{\kern0pt}\isaconst{gmk{\isacharunderscore}{\kern0pt}per}\ {\isacharparenleft}{\kern0pt}\isaconst{gms{\isacharunderscore}{\kern0pt}erT}\ \isavar{A}{\isacharparenright}{\kern0pt}\ \isaconst{gmsV}\ {\isacharbrackleft}{\kern0pt}{\isacharbrackright}{\kern0pt}\ {\isacharparenleft}{\kern0pt}\isaconst{rga{\isachardot}{\kern0pt}gmkC}\ {\isacharparenleft}{\kern0pt}\isaconst{gms{\isacharunderscore}{\kern0pt}erO}\ \isavar{c}{\isacharparenright}{\kern0pt}\ {\isacharbrackleft}{\kern0pt}{\isacharbrackright}{\kern0pt}{\isacharparenright}{\kern0pt}\ {\isacharparenleft}{\kern0pt}\isaconst{rga{\isachardot}{\kern0pt}gmkC}\ {\isacharparenleft}{\kern0pt}\isaconst{gms{\isacharunderscore}{\kern0pt}erO}\ \isavar{c}{\isacharparenright}{\kern0pt}\ {\isacharbrackleft}{\kern0pt}{\isacharbrackright}{\kern0pt}{\isacharparenright}{\kern0pt}{\isacharparenright}{\kern0pt}}%
}%
\SNIP{Hybrids-Paper-Statements:thm:gma-closed-ElEq+1-0}{%
\isakeywordONE{thm}\isamarkupfalse%
\ gma{\isacharunderscore}{\kern0pt}closed{\isacharunderscore}{\kern0pt}ElEq%
\isanewline%
}%
\SNIP{Hybrids-Paper-Statements:thm:gma-closed-ElEq+1-1}{%
\isa{{\isasymlbrakk}\isaconst{gma{\isacharunderscore}{\kern0pt}host}\ \isavar{ent}{\isacharsemicolon}{\kern0pt}\ \isaconst{gml{\isacharunderscore}{\kern0pt}der}\ {\isacharparenleft}{\kern0pt}\isaconst{JElEq}\ {\isacharbrackleft}{\kern0pt}{\isacharbrackright}{\kern0pt}\ \isavar{a}\ \isavar{b}\ \isavar{A}{\isacharparenright}{\kern0pt}{\isasymrbrakk}\ {\isasymLongrightarrow}\ \isavar{ent}\ {\isasymemptyset}\ {\isacharparenleft}{\kern0pt}\isaconst{gmk{\isacharunderscore}{\kern0pt}per}\ {\isacharparenleft}{\kern0pt}\isaconst{gms{\isacharunderscore}{\kern0pt}erT}\ \isavar{A}{\isacharparenright}{\kern0pt}\ \isaconst{gmsV}\ {\isacharbrackleft}{\kern0pt}{\isacharbrackright}{\kern0pt}\ {\isacharparenleft}{\kern0pt}\isaconst{rga{\isachardot}{\kern0pt}gmkC}\ {\isacharparenleft}{\kern0pt}\isaconst{gms{\isacharunderscore}{\kern0pt}erO}\ \isavar{a}{\isacharparenright}{\kern0pt}\ {\isacharbrackleft}{\kern0pt}{\isacharbrackright}{\kern0pt}{\isacharparenright}{\kern0pt}\ {\isacharparenleft}{\kern0pt}\isaconst{rga{\isachardot}{\kern0pt}gmkC}\ {\isacharparenleft}{\kern0pt}\isaconst{gms{\isacharunderscore}{\kern0pt}erO}\ \isavar{b}{\isacharparenright}{\kern0pt}\ {\isacharbrackleft}{\kern0pt}{\isacharbrackright}{\kern0pt}{\isacharparenright}{\kern0pt}{\isacharparenright}{\kern0pt}}%
}%
\SNIP{Hybrids-Paper-Statements:thm:gma-cmVal-B+1-0}{%
\isakeywordONE{thm}\isamarkupfalse%
\ gma{\isacharunderscore}{\kern0pt}cmVal{\isacharunderscore}{\kern0pt}B%
\isanewline%
}%
\SNIP{Hybrids-Paper-Statements:thm:gma-cmVal-B+1-1}{%
\isa{{\isasymlbrakk}\isaconst{gma{\isacharunderscore}{\kern0pt}host}\ \isavar{ent}{\isacharsemicolon}{\kern0pt}\ \isavar{ent}\ \isavar{{\isasymGamma}}\ {\isacharparenleft}{\kern0pt}\isavar{c}\ \isactrlbold N{\isacharparenright}{\kern0pt}{\isacharsemicolon}{\kern0pt}\ \isavar{ent}\ \isavar{{\isasymGamma}}\ {\isacharparenleft}{\kern0pt}\isavar{n}\ \isactrlbold N{\isacharparenright}{\kern0pt}{\isasymrbrakk}\ {\isasymLongrightarrow}\ \isavar{ent}\ \isavar{{\isasymGamma}}\ {\isacharparenleft}{\kern0pt}\isaconst{rga{\isachardot}{\kern0pt}cmVal}\ \isavar{c}\ \isavar{n}\ \isactrlbold B{\isacharparenright}{\kern0pt}}%
}%
\SNIP{Hybrids-Paper-Statements:thm:gma-exqTI+1-0}{%
\isakeywordONE{thm}\isamarkupfalse%
\ gma{\isacharunderscore}{\kern0pt}exqTI%
\isanewline%
}%
\SNIP{Hybrids-Paper-Statements:thm:gma-exqTI+1-1}{%
\isa{{\isasymlbrakk}\isaconst{gma{\isacharunderscore}{\kern0pt}host}\ \isavar{ent}{\isacharsemicolon}{\kern0pt}\ \isavar{ent}\ {\isacharparenleft}{\kern0pt}\isactrlbold v\isactrlsub {\isadigit{0}}\ \isactrlbold N\ {\isasymtriangleright}\ {\isasymupharpoonleft}\isavar{{\isasymGamma}}{\isacharparenright}{\kern0pt}\ {\isacharparenleft}{\kern0pt}\isavar{b}\ \isactrlbold B{\isacharparenright}{\kern0pt}{\isasymrbrakk}\ {\isasymLongrightarrow}\ \isavar{ent}\ \isavar{{\isasymGamma}}\ {\isacharparenleft}{\kern0pt}\isaconst{exq}\ \isavar{b}\ \isactrlbold B{\isacharparenright}{\kern0pt}}%
}%
\SNIP{Hybrids-Paper-Statements:thm:gma-impTI+1-0}{%
\isakeywordONE{thm}\isamarkupfalse%
\ gma{\isacharunderscore}{\kern0pt}impTI%
\isanewline%
}%
\SNIP{Hybrids-Paper-Statements:thm:gma-impTI+1-1}{%
\isa{{\isasymlbrakk}\isaconst{gma{\isacharunderscore}{\kern0pt}host}\ \isavar{ent}{\isacharsemicolon}{\kern0pt}\ \isavar{ent}\ \isavar{{\isasymGamma}}\ {\isacharparenleft}{\kern0pt}\isavar{a}\ \isactrlbold B{\isacharparenright}{\kern0pt}{\isacharsemicolon}{\kern0pt}\ \isavar{ent}\ \isavar{{\isasymGamma}}\ {\isacharparenleft}{\kern0pt}\isavar{b}\ \isactrlbold B{\isacharparenright}{\kern0pt}{\isasymrbrakk}\ {\isasymLongrightarrow}\ \isavar{ent}\ \isavar{{\isasymGamma}}\ {\isacharparenleft}{\kern0pt}\isavar{a}\ \isactrlbold {\isasymlongrightarrow}\ \isavar{b}\ \isactrlbold B{\isacharparenright}{\kern0pt}}%
}%
\SNIP{Hybrids-Paper-Statements:thm:gma-soundT-top+1-0}{%
\isakeywordONE{thm}\isamarkupfalse%
\ gma{\isacharunderscore}{\kern0pt}soundT{\isacharunderscore}{\kern0pt}top%
\isanewline%
}%
\SNIP{Hybrids-Paper-Statements:thm:gma-soundT-top+1-1}{%
\isa{{\isasymlbrakk}\isaconst{gma{\isacharunderscore}{\kern0pt}host}\ \isavar{ent}{\isacharsemicolon}{\kern0pt}\ \isaconst{gml{\isacharunderscore}{\kern0pt}der}\ \isavar{J}{\isacharsemicolon}{\kern0pt}\ \isaconst{gms{\isacharunderscore}{\kern0pt}gml{\isacharunderscore}{\kern0pt}vctx}\ {\isacharparenleft}{\kern0pt}\isaconst{gms{\isacharunderscore}{\kern0pt}gml{\isacharunderscore}{\kern0pt}ctx}\ \isavar{J}{\isacharparenright}{\kern0pt}{\isasymrbrakk}\ {\isasymLongrightarrow}\ \isaconst{gmk{\isacharunderscore}{\kern0pt}host{\isachardot}{\kern0pt}gmk{\isacharunderscore}{\kern0pt}holds}\ \isavar{ent}\ {\isacharparenleft}{\kern0pt}{\isasymlambda}{\isacharunderscore}{\kern0pt}{\isachardot}{\kern0pt}\ \isaconst{True}{\isacharparenright}{\kern0pt}\ \isavar{J}}%
}%
\SNIP{Hybrids-Paper-Statements:thm:gma-total-fun+1-0}{%
\isakeywordONE{thm}\isamarkupfalse%
\ gma{\isacharunderscore}{\kern0pt}total{\isacharunderscore}{\kern0pt}fun%
\isanewline%
}%
\SNIP{Hybrids-Paper-Statements:thm:gma-total-fun+1-1}{%
\isa{{\isasymlbrakk}\isaconst{gma{\isacharunderscore}{\kern0pt}host}\ \isavar{ent}{\isacharsemicolon}{\kern0pt}\ \isaconst{gml{\isacharunderscore}{\kern0pt}der}\ {\isacharparenleft}{\kern0pt}\isaconst{JEl}\ {\isacharbrackleft}{\kern0pt}{\isacharbrackright}{\kern0pt}\ \isavar{f}\ \isaconst{gpg{\isacharunderscore}{\kern0pt}ctl{\isacharunderscore}{\kern0pt}PiNN}{\isacharparenright}{\kern0pt}{\isasymrbrakk}\ {\isasymLongrightarrow}\ \isavar{ent}\ {\isasymemptyset}\ {\isacharparenleft}{\kern0pt}\isaconst{rga{\isachardot}{\kern0pt}dper}\ \isaconst{DN}\ {\isacharparenleft}{\kern0pt}\isaconst{rga{\isachardot}{\kern0pt}cmApp}\ {\isacharparenleft}{\kern0pt}\isaconst{rga{\isachardot}{\kern0pt}gmkC}\ {\isacharparenleft}{\kern0pt}\isaconst{gms{\isacharunderscore}{\kern0pt}erO}\ \isavar{f}{\isacharparenright}{\kern0pt}\ {\isacharbrackleft}{\kern0pt}{\isacharbrackright}{\kern0pt}{\isacharparenright}{\kern0pt}\ {\isacharparenleft}{\kern0pt}\isaconst{rga{\isachardot}{\kern0pt}cmNum}\ {\isacharparenleft}{\kern0pt}\isactrlbold n\isavar{m}{\isacharparenright}{\kern0pt}{\isacharparenright}{\kern0pt}{\isacharparenright}{\kern0pt}\ {\isacharparenleft}{\kern0pt}\isaconst{rga{\isachardot}{\kern0pt}cmApp}\ {\isacharparenleft}{\kern0pt}\isaconst{rga{\isachardot}{\kern0pt}gmkC}\ {\isacharparenleft}{\kern0pt}\isaconst{gms{\isacharunderscore}{\kern0pt}erO}\ \isavar{f}{\isacharparenright}{\kern0pt}\ {\isacharbrackleft}{\kern0pt}{\isacharbrackright}{\kern0pt}{\isacharparenright}{\kern0pt}\ {\isacharparenleft}{\kern0pt}\isaconst{rga{\isachardot}{\kern0pt}cmNum}\ {\isacharparenleft}{\kern0pt}\isactrlbold n\isavar{m}{\isacharparenright}{\kern0pt}{\isacharparenright}{\kern0pt}{\isacharparenright}{\kern0pt}{\isacharparenright}{\kern0pt}}%
}%
\SNIP{Hybrids-Paper-Statements:thm:gpg-ctl-open-read+1-0}{%
\isakeywordONE{thm}\isamarkupfalse%
\ gpg{\isacharunderscore}{\kern0pt}ctl{\isacharunderscore}{\kern0pt}open{\isacharunderscore}{\kern0pt}read%
\isanewline%
}%
\SNIP{Hybrids-Paper-Statements:thm:gpg-ctl-open-read+1-1}{%
\isa{\isaconst{gma{\isacharunderscore}{\kern0pt}host}\ \isavar{ent}\ {\isasymLongrightarrow}\ \isavar{ent}\ {\isasymemptyset}\ {\isacharparenleft}{\kern0pt}\isaconst{gmk{\isacharunderscore}{\kern0pt}per}\ \isaconst{gmsNat}\ {\isacharparenleft}{\kern0pt}\isaconst{gms{\isacharunderscore}{\kern0pt}upS}\ \isaconst{gmsV}{\isacharparenright}{\kern0pt}\ {\isacharbrackleft}{\kern0pt}\isaconst{rga{\isachardot}{\kern0pt}gmkC}\ {\isacharparenleft}{\kern0pt}\isaconst{gms{\isacharunderscore}{\kern0pt}erO}\ \isaconst{gma{\isacharunderscore}{\kern0pt}ex{\isacharunderscore}{\kern0pt}A{\isadigit{0}}}{\isacharparenright}{\kern0pt}\ {\isacharbrackleft}{\kern0pt}{\isacharbrackright}{\kern0pt}{\isacharbrackright}{\kern0pt}\ {\isacharparenleft}{\kern0pt}\isaconst{rga{\isachardot}{\kern0pt}gmkC}\ {\isacharparenleft}{\kern0pt}\isaconst{gms{\isacharunderscore}{\kern0pt}subO}\ {\isacharparenleft}{\kern0pt}\isaconst{gms{\isacharunderscore}{\kern0pt}upS}\ \isaconst{gmsV}{\isacharparenright}{\kern0pt}\ {\isacharparenleft}{\kern0pt}\isaconst{gms{\isacharunderscore}{\kern0pt}erO}\ {\isacharparenleft}{\kern0pt}\isaconst{gmlApp}\ {\isacharparenleft}{\kern0pt}\isaconst{gmlV}\ {\isadigit{0}}{\isacharparenright}{\kern0pt}\ \isaconst{gpg{\isacharunderscore}{\kern0pt}ctl{\isacharunderscore}{\kern0pt}idf}{\isacharparenright}{\kern0pt}{\isacharparenright}{\kern0pt}{\isacharparenright}{\kern0pt}\ {\isacharbrackleft}{\kern0pt}\isaconst{rga{\isachardot}{\kern0pt}gmkC}\ {\isacharparenleft}{\kern0pt}\isaconst{gms{\isacharunderscore}{\kern0pt}erO}\ \isaconst{gma{\isacharunderscore}{\kern0pt}ex{\isacharunderscore}{\kern0pt}A{\isadigit{0}}}{\isacharparenright}{\kern0pt}\ {\isacharbrackleft}{\kern0pt}{\isacharbrackright}{\kern0pt}{\isacharbrackright}{\kern0pt}{\isacharparenright}{\kern0pt}\ {\isacharparenleft}{\kern0pt}\isaconst{rga{\isachardot}{\kern0pt}gmkC}\ {\isacharparenleft}{\kern0pt}\isaconst{gms{\isacharunderscore}{\kern0pt}subO}\ {\isacharparenleft}{\kern0pt}\isaconst{gms{\isacharunderscore}{\kern0pt}upS}\ \isaconst{gmsV}{\isacharparenright}{\kern0pt}\ {\isacharparenleft}{\kern0pt}\isaconst{gms{\isacharunderscore}{\kern0pt}erO}\ {\isacharparenleft}{\kern0pt}\isaconst{gmlApp}\ {\isacharparenleft}{\kern0pt}\isaconst{gmlV}\ {\isadigit{0}}{\isacharparenright}{\kern0pt}\ \isaconst{gpg{\isacharunderscore}{\kern0pt}ctl{\isacharunderscore}{\kern0pt}idf}{\isacharparenright}{\kern0pt}{\isacharparenright}{\kern0pt}{\isacharparenright}{\kern0pt}\ {\isacharbrackleft}{\kern0pt}\isaconst{rga{\isachardot}{\kern0pt}gmkC}\ {\isacharparenleft}{\kern0pt}\isaconst{gms{\isacharunderscore}{\kern0pt}erO}\ \isaconst{gma{\isacharunderscore}{\kern0pt}ex{\isacharunderscore}{\kern0pt}A{\isadigit{0}}}{\isacharparenright}{\kern0pt}\ {\isacharbrackleft}{\kern0pt}{\isacharbrackright}{\kern0pt}{\isacharbrackright}{\kern0pt}{\isacharparenright}{\kern0pt}{\isacharparenright}{\kern0pt}}%
}%
\SNIP{Hybrids-Paper-Statements:thm:rim-host-ati+1-0}{%
\isakeywordONE{thm}\isamarkupfalse%
\ rim{\isacharunderscore}{\kern0pt}host{\isacharunderscore}{\kern0pt}ati%
\isanewline%
}%
\SNIP{Hybrids-Paper-Statements:thm:rim-host-ati+1-1}{%
\isa{\isaconst{gma{\isacharunderscore}{\kern0pt}host}\ \isavar{ent}\ {\isasymLongrightarrow}\ \isaconst{rim{\isacharunderscore}{\kern0pt}host}\ \isaconst{wft}\ \isaconst{hstep}\ \isavar{ent}\ {\isacharparenleft}{\kern0pt}{\isasymlambda}{\isacharunderscore}{\kern0pt}{\isachardot}{\kern0pt}\ \isaconst{True}{\isacharparenright}{\kern0pt}\ \isaconst{rim{\isacharunderscore}{\kern0pt}impR}}%
}%
\SNIP{Hybrids-Paper-Statements:thm:rim-host-top-ati+1-0}{%
\isakeywordONE{thm}\isamarkupfalse%
\ rim{\isacharunderscore}{\kern0pt}host{\isacharunderscore}{\kern0pt}top{\isacharunderscore}{\kern0pt}ati%
\isanewline%
}%
\SNIP{Hybrids-Paper-Statements:thm:rim-host-top-ati+1-1}{%
\isa{\isaconst{gma{\isacharunderscore}{\kern0pt}host}\ \isavar{ent}\ {\isasymLongrightarrow}\ \isaconst{rim{\isacharunderscore}{\kern0pt}host{\isacharunderscore}{\kern0pt}top}\ \isaconst{wft}\ \isaconst{hstep}\ \isavar{ent}\ \isaconst{rim{\isacharunderscore}{\kern0pt}impR}}%
}%
\SNIP{Hybrids-Paper-Statements:context:gma-omhost+3-0}{%
\isakeywordONE{context}\isamarkupfalse%
\ gma{\isacharunderscore}{\kern0pt}omhost%
}%
\SNIP{Hybrids-Paper-Statements:thm:gma-bot+1-0}{%
\isakeywordONE{thm}\isamarkupfalse%
\ gma{\isacharunderscore}{\kern0pt}bot%
\isanewline%
}%
\SNIP{Hybrids-Paper-Statements:thm:gma-bot+1-1}{%
\isa{{\isasymlbrakk}\isaconst{gma{\isacharunderscore}{\kern0pt}omhost}\ \isavar{ent}{\isacharsemicolon}{\kern0pt}\ \isavar{ent}\ {\isasymemptyset}\ {\isacharparenleft}{\kern0pt}\isactrlbold S\ \isactrlbold {\isadigit{0}}\ \isactrlbold {\isacharequal}{\kern0pt}\ \isactrlbold {\isadigit{0}}{\isacharparenright}{\kern0pt}{\isasymrbrakk}\ {\isasymLongrightarrow}\ \isaconst{False}}%
}%
\SNIP{Hybrids-Paper-Statements:thm:gma-codeval-N-eq+1-0}{%
\isakeywordONE{thm}\isamarkupfalse%
\ gma{\isacharunderscore}{\kern0pt}codeval{\isacharunderscore}{\kern0pt}N{\isacharunderscore}{\kern0pt}eq%
\isanewline%
}%
\SNIP{Hybrids-Paper-Statements:thm:gma-codeval-N-eq+1-1}{%
\isa{{\isasymlbrakk}\isaconst{gma{\isacharunderscore}{\kern0pt}omhost}\ \isavar{ent}{\isacharsemicolon}{\kern0pt}\ \isaconst{gml{\isacharunderscore}{\kern0pt}der}\ {\isacharparenleft}{\kern0pt}\isaconst{JElEq}\ {\isacharbrackleft}{\kern0pt}{\isacharbrackright}{\kern0pt}\ \isavar{a}\ \isavar{b}\ \isaconst{gmlNat}{\isacharparenright}{\kern0pt}{\isasymrbrakk}\ {\isasymLongrightarrow}\ {\isasymexists}\isabound{n}{\isachardot}{\kern0pt}\ \isavar{ent}\ {\isasymemptyset}\ {\isacharparenleft}{\kern0pt}\isaconst{rga{\isachardot}{\kern0pt}cmVal}\ {\isacharparenleft}{\kern0pt}\isaconst{rga{\isachardot}{\kern0pt}gmkC}\ {\isacharparenleft}{\kern0pt}\isaconst{gms{\isacharunderscore}{\kern0pt}erO}\ \isavar{a}{\isacharparenright}{\kern0pt}\ {\isacharbrackleft}{\kern0pt}{\isacharbrackright}{\kern0pt}{\isacharparenright}{\kern0pt}\ {\isacharparenleft}{\kern0pt}\isactrlbold n\isabound{n}{\isacharparenright}{\kern0pt}{\isacharparenright}{\kern0pt}\ {\isasymand}\ \isavar{ent}\ {\isasymemptyset}\ {\isacharparenleft}{\kern0pt}\isaconst{rga{\isachardot}{\kern0pt}cmVal}\ {\isacharparenleft}{\kern0pt}\isaconst{rga{\isachardot}{\kern0pt}gmkC}\ {\isacharparenleft}{\kern0pt}\isaconst{gms{\isacharunderscore}{\kern0pt}erO}\ \isavar{b}{\isacharparenright}{\kern0pt}\ {\isacharbrackleft}{\kern0pt}{\isacharbrackright}{\kern0pt}{\isacharparenright}{\kern0pt}\ {\isacharparenleft}{\kern0pt}\isactrlbold n\isabound{n}{\isacharparenright}{\kern0pt}{\isacharparenright}{\kern0pt}}%
}%
\SNIP{Hybrids-Paper-Statements:thm:gma-dperN-val+1-0}{%
\isakeywordONE{thm}\isamarkupfalse%
\ gma{\isacharunderscore}{\kern0pt}dperN{\isacharunderscore}{\kern0pt}val%
\isanewline%
}%
\SNIP{Hybrids-Paper-Statements:thm:gma-dperN-val+1-1}{%
\isa{{\isasymlbrakk}\isaconst{gma{\isacharunderscore}{\kern0pt}omhost}\ \isavar{ent}{\isacharsemicolon}{\kern0pt}\ \isaconst{prf{\isacharunderscore}{\kern0pt}derives{\isachardot}{\kern0pt}entails}\ \isaconst{rga{\isachardot}{\kern0pt}derives}\ {\isasymemptyset}\ {\isacharparenleft}{\kern0pt}\isavar{c}\ \isactrlbold N{\isacharparenright}{\kern0pt}{\isacharsemicolon}{\kern0pt}\ \isaconst{prf{\isacharunderscore}{\kern0pt}derives{\isachardot}{\kern0pt}entails}\ \isaconst{rga{\isachardot}{\kern0pt}derives}\ {\isasymemptyset}\ {\isacharparenleft}{\kern0pt}\isavar{d}\ \isactrlbold N{\isacharparenright}{\kern0pt}{\isacharsemicolon}{\kern0pt}\ \isavar{ent}\ {\isasymemptyset}\ {\isacharparenleft}{\kern0pt}\isaconst{rga{\isachardot}{\kern0pt}dper}\ \isaconst{DN}\ \isavar{c}\ \isavar{d}{\isacharparenright}{\kern0pt}{\isasymrbrakk}\ {\isasymLongrightarrow}\ {\isasymexists}\isabound{n}{\isachardot}{\kern0pt}\ \isavar{ent}\ {\isasymemptyset}\ {\isacharparenleft}{\kern0pt}\isaconst{rga{\isachardot}{\kern0pt}cmVal}\ \isavar{c}\ {\isacharparenleft}{\kern0pt}\isactrlbold n\isabound{n}{\isacharparenright}{\kern0pt}{\isacharparenright}{\kern0pt}\ {\isasymand}\ \isavar{ent}\ {\isasymemptyset}\ {\isacharparenleft}{\kern0pt}\isaconst{rga{\isachardot}{\kern0pt}cmVal}\ \isavar{d}\ {\isacharparenleft}{\kern0pt}\isactrlbold n\isabound{n}{\isacharparenright}{\kern0pt}{\isacharparenright}{\kern0pt}}%
}%
\SNIP{Hybrids-Paper-Statements:thm:gma-om-num+1-0}{%
\isakeywordONE{thm}\isamarkupfalse%
\ gma{\isacharunderscore}{\kern0pt}om{\isacharunderscore}{\kern0pt}num%
\isanewline%
}%
\SNIP{Hybrids-Paper-Statements:thm:gma-om-num+1-1}{%
\isa{{\isasymlbrakk}\isaconst{gma{\isacharunderscore}{\kern0pt}omhost}\ \isavar{ent}{\isacharsemicolon}{\kern0pt}\ \isavar{ent}\ {\isasymemptyset}\ {\isacharparenleft}{\kern0pt}\isactrlbold n\isavar{a}\ \isactrlbold {\isacharequal}{\kern0pt}\ \isactrlbold n\isavar{b}{\isacharparenright}{\kern0pt}{\isasymrbrakk}\ {\isasymLongrightarrow}\ \isavar{a}\ {\isacharequal}{\kern0pt}\ \isavar{b}}%
}%
\SNIP{Hybrids-Paper-Statements:thm:gpg-ctl-T-wrong+1-0}{%
\isakeywordONE{thm}\isamarkupfalse%
\ gpg{\isacharunderscore}{\kern0pt}ctl{\isacharunderscore}{\kern0pt}T{\isacharunderscore}{\kern0pt}wrong%
\isanewline%
}%
\SNIP{Hybrids-Paper-Statements:thm:gpg-ctl-T-wrong+1-1}{%
\isa{\isaconst{gma{\isacharunderscore}{\kern0pt}omhost}\ \isavar{ent}\ {\isasymLongrightarrow}\ {\isasymnot}\ \isaconst{gml{\isacharunderscore}{\kern0pt}der}\ {\isacharparenleft}{\kern0pt}\isaconst{JElEq}\ {\isacharbrackleft}{\kern0pt}{\isacharbrackright}{\kern0pt}\ \isaconst{gpg{\isacharunderscore}{\kern0pt}ctl{\isacharunderscore}{\kern0pt}T}\ {\isacharparenleft}{\kern0pt}\isaconst{gmlSuc}\ \isaconst{gmlZero}{\isacharparenright}{\kern0pt}\ \isaconst{gmlNat}{\isacharparenright}{\kern0pt}}%
}%
\SNIP{Hybrids-Paper-Statements:context:gcalc-strip+1-0}{%
\isakeywordONE{context}\isamarkupfalse%
\ gcalc{\isacharunderscore}{\kern0pt}strip%
}%
\SNIP{Hybrids-Paper-Statements:thm:gmk-C-N+1-0}{%
\isakeywordONE{thm}\isamarkupfalse%
\ gmk{\isacharunderscore}{\kern0pt}C{\isacharunderscore}{\kern0pt}N%
\isanewline%
}%
\SNIP{Hybrids-Paper-Statements:thm:gmk-C-N+1-1}{%
\isa{{\isasymlbrakk}\isaconst{gcalc{\isacharunderscore}{\kern0pt}strip}\ \isavar{ent}{\isacharsemicolon}{\kern0pt}\ \isaconst{gcalc{\isacharunderscore}{\kern0pt}strip{\isachardot}{\kern0pt}gmk{\isacharunderscore}{\kern0pt}envN}\ \isavar{ent}\ \isavar{{\isasymGamma}}\ \isavar{{\isasymrho}}{\isasymrbrakk}\ {\isasymLongrightarrow}\ \isavar{ent}\ \isavar{{\isasymGamma}}\ {\isacharparenleft}{\kern0pt}\isaconst{rga{\isachardot}{\kern0pt}gmkC}\ \isavar{t}\ \isavar{{\isasymrho}}\ \isactrlbold N{\isacharparenright}{\kern0pt}}%
}%
\SNIP{Hybrids-Paper-Statements:thm:gmk-N-app+1-0}{%
\isakeywordONE{thm}\isamarkupfalse%
\ gmk{\isacharunderscore}{\kern0pt}N{\isacharunderscore}{\kern0pt}app%
\isanewline%
}%
\SNIP{Hybrids-Paper-Statements:thm:gmk-N-app+1-1}{%
\isa{{\isasymlbrakk}\isaconst{gcalc{\isacharunderscore}{\kern0pt}strip}\ \isavar{ent}{\isacharsemicolon}{\kern0pt}\ \isavar{ent}\ \isavar{{\isasymGamma}}\ {\isacharparenleft}{\kern0pt}\isavar{a}\ \isactrlbold N{\isacharparenright}{\kern0pt}{\isacharsemicolon}{\kern0pt}\ \isavar{ent}\ \isavar{{\isasymGamma}}\ {\isacharparenleft}{\kern0pt}\isavar{b}\ \isactrlbold N{\isacharparenright}{\kern0pt}{\isasymrbrakk}\ {\isasymLongrightarrow}\ \isavar{ent}\ \isavar{{\isasymGamma}}\ {\isacharparenleft}{\kern0pt}\isaconst{rga{\isachardot}{\kern0pt}cmApp}\ \isavar{a}\ \isavar{b}\ \isactrlbold N{\isacharparenright}{\kern0pt}}%
}%
\SNIP{Hybrids-Paper-Statements:thm:gmk-andTI+1-0}{%
\isakeywordONE{thm}\isamarkupfalse%
\ gmk{\isacharunderscore}{\kern0pt}andTI%
\isanewline%
}%
\SNIP{Hybrids-Paper-Statements:thm:gmk-andTI+1-1}{%
\isa{{\isasymlbrakk}\isaconst{gcalc{\isacharunderscore}{\kern0pt}strip}\ \isavar{ent}{\isacharsemicolon}{\kern0pt}\ \isavar{ent}\ \isavar{{\isasymGamma}}\ {\isacharparenleft}{\kern0pt}\isavar{a}\ \isactrlbold B{\isacharparenright}{\kern0pt}{\isacharsemicolon}{\kern0pt}\ \isavar{ent}\ \isavar{{\isasymGamma}}\ {\isacharparenleft}{\kern0pt}\isavar{b}\ \isactrlbold B{\isacharparenright}{\kern0pt}{\isasymrbrakk}\ {\isasymLongrightarrow}\ \isavar{ent}\ \isavar{{\isasymGamma}}\ {\isacharparenleft}{\kern0pt}\isavar{a}\ \isactrlbold {\isasymand}\ \isavar{b}\ \isactrlbold B{\isacharparenright}{\kern0pt}}%
}%
\SNIP{Hybrids-Paper-Statements:thm:gmk-cmVal-exq+1-0}{%
\isakeywordONE{thm}\isamarkupfalse%
\ gmk{\isacharunderscore}{\kern0pt}cmVal{\isacharunderscore}{\kern0pt}exq%
\isanewline%
}%
\SNIP{Hybrids-Paper-Statements:thm:gmk-cmVal-exq+1-1}{%
\isa{\isaconst{gcalc{\isacharunderscore}{\kern0pt}strip}\ \isavar{ent}\ {\isasymLongrightarrow}\ \isaconst{rga{\isachardot}{\kern0pt}cmVal}\ \isavar{c}\ \isavar{n}\ {\isacharequal}{\kern0pt}\ \isaconst{exq}\ {\isacharparenleft}{\kern0pt}\isaconst{gmk{\isacharunderscore}{\kern0pt}run}\ {\isacharparenleft}{\kern0pt}{\isasymupharpoonleft}\isavar{c}{\isacharparenright}{\kern0pt}\ \isactrlbold v\isactrlsub {\isadigit{0}}\ \isactrlbold {\isacharequal}{\kern0pt}\ \isaconst{gmk{\isacharunderscore}{\kern0pt}vst}\ {\isacharparenleft}{\kern0pt}{\isasymupharpoonleft}\isavar{n}{\isacharparenright}{\kern0pt}{\isacharparenright}{\kern0pt}}%
}%
\SNIP{Hybrids-Paper-Statements:thm:gmk-exqI+1-0}{%
\isakeywordONE{thm}\isamarkupfalse%
\ gmk{\isacharunderscore}{\kern0pt}exqI%
\isanewline%
}%
\SNIP{Hybrids-Paper-Statements:thm:gmk-exqI+1-1}{%
\isa{{\isasymlbrakk}\isaconst{gcalc{\isacharunderscore}{\kern0pt}strip}\ \isavar{ent}{\isacharsemicolon}{\kern0pt}\ \isavar{ent}\ \isavar{{\isasymGamma}}\ {\isacharparenleft}{\kern0pt}\isaconst{bsub}\ \isavar{a}\ \isavar{D}{\isacharparenright}{\kern0pt}{\isacharsemicolon}{\kern0pt}\ \isavar{ent}\ \isavar{{\isasymGamma}}\ {\isacharparenleft}{\kern0pt}\isavar{a}\ \isactrlbold N{\isacharparenright}{\kern0pt}{\isasymrbrakk}\ {\isasymLongrightarrow}\ \isavar{ent}\ \isavar{{\isasymGamma}}\ {\isacharparenleft}{\kern0pt}\isaconst{exq}\ \isavar{D}{\isacharparenright}{\kern0pt}}%
}%
\SNIP{Hybrids-Paper-Statements:thm:gmk-host-pos+1-0}{%
\isakeywordONE{thm}\isamarkupfalse%
\ gmk{\isacharunderscore}{\kern0pt}host{\isacharunderscore}{\kern0pt}pos%
\isanewline%
}%
\SNIP{Hybrids-Paper-Statements:thm:gmk-host-pos+1-1}{%
\isa{\isaconst{gcalc{\isacharunderscore}{\kern0pt}strip}\ \isavar{ent}\ {\isasymLongrightarrow}\ \isaconst{gmk{\isacharunderscore}{\kern0pt}host}\ \isavar{ent}\ \isaconst{gmk{\isacharunderscore}{\kern0pt}pos}}%
}%
\SNIP{Hybrids-Paper-Statements:thm:gmk-matN-B+1-0}{%
\isakeywordONE{thm}\isamarkupfalse%
\ gmk{\isacharunderscore}{\kern0pt}matN{\isacharunderscore}{\kern0pt}B%
\isanewline%
}%
\SNIP{Hybrids-Paper-Statements:thm:gmk-matN-B+1-1}{%
\isa{{\isasymlbrakk}\isaconst{gcalc{\isacharunderscore}{\kern0pt}strip}\ \isavar{ent}{\isacharsemicolon}{\kern0pt}\ \isavar{ent}\ \isavar{{\isasymGamma}}\ {\isacharparenleft}{\kern0pt}\isavar{x}\ \isactrlbold N{\isacharparenright}{\kern0pt}{\isacharsemicolon}{\kern0pt}\ \isavar{ent}\ \isavar{{\isasymGamma}}\ {\isacharparenleft}{\kern0pt}\isavar{x{\isacharprime}{\kern0pt}}\ \isactrlbold N{\isacharparenright}{\kern0pt}{\isacharsemicolon}{\kern0pt}\ \isavar{ent}\ \isavar{{\isasymGamma}}\ {\isacharparenleft}{\kern0pt}\isavar{n}\ \isactrlbold N{\isacharparenright}{\kern0pt}{\isacharsemicolon}{\kern0pt}\ \isavar{ent}\ \isavar{{\isasymGamma}}\ {\isacharparenleft}{\kern0pt}\isavar{kk}\ \isactrlbold N{\isacharparenright}{\kern0pt}{\isasymrbrakk}\ {\isasymLongrightarrow}\ \isavar{ent}\ \isavar{{\isasymGamma}}\ {\isacharparenleft}{\kern0pt}\isaconst{gmk{\isacharunderscore}{\kern0pt}matN}\ \isavar{x}\ \isavar{x{\isacharprime}{\kern0pt}}\ \isavar{n}\ \isavar{kk}\ \isactrlbold B{\isacharparenright}{\kern0pt}}%
}%
\SNIP{Hybrids-Paper-Statements:thm:gmk-mat-B+1-0}{%
\isakeywordONE{thm}\isamarkupfalse%
\ gmk{\isacharunderscore}{\kern0pt}mat{\isacharunderscore}{\kern0pt}B%
\isanewline%
}%
\SNIP{Hybrids-Paper-Statements:thm:gmk-mat-B+1-1}{%
\isa{{\isasymlbrakk}\isaconst{gcalc{\isacharunderscore}{\kern0pt}strip}\ \isavar{ent}{\isacharsemicolon}{\kern0pt}\ \isaconst{gmk{\isacharunderscore}{\kern0pt}pos}\ \isavar{X}{\isacharsemicolon}{\kern0pt}\ \isaconst{gcalc{\isacharunderscore}{\kern0pt}strip{\isachardot}{\kern0pt}gmk{\isacharunderscore}{\kern0pt}envN}\ \isavar{ent}\ \isavar{{\isasymGamma}}\ \isavar{{\isasymrho}}{\isacharsemicolon}{\kern0pt}\ \isavar{ent}\ \isavar{{\isasymGamma}}\ {\isacharparenleft}{\kern0pt}\isavar{x}\ \isactrlbold N{\isacharparenright}{\kern0pt}{\isacharsemicolon}{\kern0pt}\ \isavar{ent}\ \isavar{{\isasymGamma}}\ {\isacharparenleft}{\kern0pt}\isavar{x{\isacharprime}{\kern0pt}}\ \isactrlbold N{\isacharparenright}{\kern0pt}{\isacharsemicolon}{\kern0pt}\ \isavar{ent}\ \isavar{{\isasymGamma}}\ {\isacharparenleft}{\kern0pt}\isavar{w}\ \isactrlbold N{\isacharparenright}{\kern0pt}{\isasymrbrakk}\ {\isasymLongrightarrow}\ \isavar{ent}\ \isavar{{\isasymGamma}}\ {\isacharparenleft}{\kern0pt}\isaconst{gmk{\isacharunderscore}{\kern0pt}mat}\ \isavar{X}\ \isavar{{\isasymtau}}\ \isavar{{\isasymrho}}\ \isavar{x}\ \isavar{x{\isacharprime}{\kern0pt}}\ \isavar{w}\ \isactrlbold B{\isacharparenright}{\kern0pt}}%
}%
\SNIP{Hybrids-Paper-Statements:thm:gmk-run-N+1-0}{%
\isakeywordONE{thm}\isamarkupfalse%
\ gmk{\isacharunderscore}{\kern0pt}run{\isacharunderscore}{\kern0pt}N%
\isanewline%
}%
\SNIP{Hybrids-Paper-Statements:thm:gmk-run-N+1-1}{%
\isa{{\isasymlbrakk}\isaconst{gcalc{\isacharunderscore}{\kern0pt}strip}\ \isavar{ent}{\isacharsemicolon}{\kern0pt}\ \isavar{ent}\ \isavar{{\isasymGamma}}\ {\isacharparenleft}{\kern0pt}\isavar{c}\ \isactrlbold N{\isacharparenright}{\kern0pt}{\isacharsemicolon}{\kern0pt}\ \isavar{ent}\ \isavar{{\isasymGamma}}\ {\isacharparenleft}{\kern0pt}\isavar{k}\ \isactrlbold N{\isacharparenright}{\kern0pt}{\isasymrbrakk}\ {\isasymLongrightarrow}\ \isavar{ent}\ \isavar{{\isasymGamma}}\ {\isacharparenleft}{\kern0pt}\isaconst{gmk{\isacharunderscore}{\kern0pt}run}\ \isavar{c}\ \isavar{k}\ \isactrlbold N{\isacharparenright}{\kern0pt}}%
}%
\SNIP{Hybrids-Paper-Statements:thm:gmk-vst-N+1-0}{%
\isakeywordONE{thm}\isamarkupfalse%
\ gmk{\isacharunderscore}{\kern0pt}vst{\isacharunderscore}{\kern0pt}N%
\isanewline%
}%
\SNIP{Hybrids-Paper-Statements:thm:gmk-vst-N+1-1}{%
\isa{{\isasymlbrakk}\isaconst{gcalc{\isacharunderscore}{\kern0pt}strip}\ \isavar{ent}{\isacharsemicolon}{\kern0pt}\ \isavar{ent}\ \isavar{{\isasymGamma}}\ {\isacharparenleft}{\kern0pt}\isavar{n}\ \isactrlbold N{\isacharparenright}{\kern0pt}{\isasymrbrakk}\ {\isasymLongrightarrow}\ \isavar{ent}\ \isavar{{\isasymGamma}}\ {\isacharparenleft}{\kern0pt}\isaconst{gmk{\isacharunderscore}{\kern0pt}vst}\ \isavar{n}\ \isactrlbold N{\isacharparenright}{\kern0pt}}%
}%
\SNIP{Hybrids-Paper-Statements:thm:rim-hyp-per+2-0}{%
\isakeywordONE{thm}\isamarkupfalse%
\ rim{\isacharunderscore}{\kern0pt}hyp{\isacharunderscore}{\kern0pt}per%
\isanewline%
}%
\SNIP{Hybrids-Paper-Statements:thm:rim-hyp-per+2-1}{%
\isa{{\isasymlbrakk}\isaconst{gcalc{\isacharunderscore}{\kern0pt}strip}\ \isavar{ent}{\isacharsemicolon}{\kern0pt}\ \isavar{ent}\ \isavar{{\isasymGamma}}\ {\isacharparenleft}{\kern0pt}\isaconst{rim{\isacharunderscore}{\kern0pt}hyp}\ \isavar{imp}\ \isavar{X}\ \isavar{{\isasymtau}}\ \isavar{{\isasymrho}}\ \isavar{x}\ \isavar{x{\isacharprime}{\kern0pt}}\ \isavar{w}{\isacharparenright}{\kern0pt}{\isacharsemicolon}{\kern0pt}\ \isaconst{gcalc{\isacharunderscore}{\kern0pt}strip{\isachardot}{\kern0pt}gmk{\isacharunderscore}{\kern0pt}envN}\ \isavar{ent}\ \isavar{{\isasymGamma}}\ \isavar{{\isasymrho}}{\isacharsemicolon}{\kern0pt}\ \isavar{ent}\ \isavar{{\isasymGamma}}\ {\isacharparenleft}{\kern0pt}\isavar{x}\ \isactrlbold N{\isacharparenright}{\kern0pt}{\isacharsemicolon}{\kern0pt}\ \isavar{ent}\ \isavar{{\isasymGamma}}\ {\isacharparenleft}{\kern0pt}\isavar{x{\isacharprime}{\kern0pt}}\ \isactrlbold N{\isacharparenright}{\kern0pt}{\isacharsemicolon}{\kern0pt}\ \isavar{ent}\ \isavar{{\isasymGamma}}\ {\isacharparenleft}{\kern0pt}\isavar{w}\ \isactrlbold N{\isacharparenright}{\kern0pt}{\isasymrbrakk}\ {\isasymLongrightarrow}\ \isavar{ent}\ \isavar{{\isasymGamma}}\ {\isacharparenleft}{\kern0pt}\isaconst{rim{\isacharunderscore}{\kern0pt}per}\ \isavar{imp}\ \isavar{X}\ \isavar{{\isasymtau}}\ \isavar{{\isasymrho}}\ \isavar{x}\ \isavar{x{\isacharprime}{\kern0pt}}{\isacharparenright}{\kern0pt}}%
}%
\SNIP{Hybrids-Paper-Statements:context:gmk-host+3-0}{%
\isakeywordONE{context}\isamarkupfalse%
\ gmk{\isacharunderscore}{\kern0pt}host%
}%
\SNIP{Hybrids-Paper-Statements:thm:gmk-N01-E+1-0}{%
\isakeywordONE{thm}\isamarkupfalse%
\ gmk{\isacharunderscore}{\kern0pt}N{\isadigit{0}}{\isadigit{1}}{\isacharunderscore}{\kern0pt}E%
\isanewline%
}%
\SNIP{Hybrids-Paper-Statements:thm:gmk-N01-E+1-1}{%
\isa{{\isasymlbrakk}\isaconst{gmk{\isacharunderscore}{\kern0pt}host}\ \isavar{ent}\ \isavar{adm}{\isacharsemicolon}{\kern0pt}\ \isavar{ent}\ \isavar{{\isasymTheta}}\ {\isacharparenleft}{\kern0pt}\isaconst{rga{\isachardot}{\kern0pt}dper}\ \isaconst{DN}\ {\isacharparenleft}{\kern0pt}\isaconst{rga{\isachardot}{\kern0pt}cmNum}\ \isactrlbold {\isadigit{0}}{\isacharparenright}{\kern0pt}\ {\isacharparenleft}{\kern0pt}\isaconst{rga{\isachardot}{\kern0pt}cmApp}\ \isaconst{rga{\isachardot}{\kern0pt}cmSuc}\ {\isacharparenleft}{\kern0pt}\isaconst{rga{\isachardot}{\kern0pt}cmNum}\ \isactrlbold {\isadigit{0}}{\isacharparenright}{\kern0pt}{\isacharparenright}{\kern0pt}{\isacharparenright}{\kern0pt}{\isacharsemicolon}{\kern0pt}\ \isaconst{wft}\ \isavar{c}{\isasymrbrakk}\ {\isasymLongrightarrow}\ \isavar{ent}\ \isavar{{\isasymTheta}}\ \isavar{c}}%
}%
\SNIP{Hybrids-Paper-Statements:thm:gmk-N-val+1-0}{%
\isakeywordONE{thm}\isamarkupfalse%
\ gmk{\isacharunderscore}{\kern0pt}N{\isacharunderscore}{\kern0pt}val%
\isanewline%
}%
\SNIP{Hybrids-Paper-Statements:thm:gmk-N-val+1-1}{%
\isa{{\isasymlbrakk}\isaconst{gmk{\isacharunderscore}{\kern0pt}host}\ \isavar{ent}\ \isavar{adm}{\isacharsemicolon}{\kern0pt}\ \isavar{ent}\ \isavar{{\isasymTheta}}\ {\isacharparenleft}{\kern0pt}\isavar{n}\ \isactrlbold N{\isacharparenright}{\kern0pt}{\isasymrbrakk}\ {\isasymLongrightarrow}\ \isavar{ent}\ \isavar{{\isasymTheta}}\ {\isacharparenleft}{\kern0pt}\isaconst{gmk{\isacharunderscore}{\kern0pt}per}\ \isaconst{gmsNat}\ \isavar{{\isasymtau}}\ \isavar{{\isasymrho}}\ {\isacharparenleft}{\kern0pt}\isaconst{rga{\isachardot}{\kern0pt}cmNum}\ \isavar{n}{\isacharparenright}{\kern0pt}\ {\isacharparenleft}{\kern0pt}\isaconst{rga{\isachardot}{\kern0pt}cmNum}\ \isavar{n}{\isacharparenright}{\kern0pt}{\isacharparenright}{\kern0pt}}%
}%
\SNIP{Hybrids-Paper-Statements:thm:gmk-adm-decS+1-0}{%
\isakeywordONE{thm}\isamarkupfalse%
\ gmk{\isacharunderscore}{\kern0pt}adm{\isacharunderscore}{\kern0pt}decS%
\isanewline%
}%
\SNIP{Hybrids-Paper-Statements:thm:gmk-adm-decS+1-1}{%
\isa{{\isasymlbrakk}\isaconst{gmk{\isacharunderscore}{\kern0pt}host}\ \isavar{ent}\ \isavar{adm}{\isacharsemicolon}{\kern0pt}\ \isavar{adm}\ \isavar{X}{\isacharsemicolon}{\kern0pt}\ {\isasymforall}\isabound{e}{\isasymin}\isaconst{set}\ \isavar{{\isasymrho}}{\isachardot}{\kern0pt}\ \isavar{ent}\ \isavar{{\isasymGamma}}\ {\isacharparenleft}{\kern0pt}\isabound{e}\ \isactrlbold N{\isacharparenright}{\kern0pt}{\isacharsemicolon}{\kern0pt}\ \isavar{ent}\ \isavar{{\isasymGamma}}\ {\isacharparenleft}{\kern0pt}\isavar{x}\ \isactrlbold N{\isacharparenright}{\kern0pt}{\isacharsemicolon}{\kern0pt}\ \isavar{ent}\ \isavar{{\isasymGamma}}\ {\isacharparenleft}{\kern0pt}\isavar{x{\isacharprime}{\kern0pt}}\ \isactrlbold N{\isacharparenright}{\kern0pt}{\isacharsemicolon}{\kern0pt}\ \isavar{ent}\ \isavar{{\isasymGamma}}\ {\isacharparenleft}{\kern0pt}\isavar{w}\ \isactrlbold N{\isacharparenright}{\kern0pt}{\isasymrbrakk}\ {\isasymLongrightarrow}\ \isavar{ent}\ \isavar{{\isasymGamma}}\ {\isacharparenleft}{\kern0pt}\isaconst{gmk{\isacharunderscore}{\kern0pt}hyp}\ \isavar{X}\ \isavar{{\isasymtau}}\ \isavar{{\isasymrho}}\ \isavar{x}\ \isavar{x{\isacharprime}{\kern0pt}}\ \isavar{w}\ \isactrlbold B{\isacharparenright}{\kern0pt}}%
}%
\SNIP{Hybrids-Paper-Statements:thm:gmk-fin0-E+1-0}{%
\isakeywordONE{thm}\isamarkupfalse%
\ gmk{\isacharunderscore}{\kern0pt}fin{\isadigit{0}}{\isacharunderscore}{\kern0pt}E%
\isanewline%
}%
\SNIP{Hybrids-Paper-Statements:thm:gmk-fin0-E+1-1}{%
\isa{{\isasymlbrakk}\isaconst{gmk{\isacharunderscore}{\kern0pt}host}\ \isavar{ent}\ \isavar{adm}{\isacharsemicolon}{\kern0pt}\ \isavar{ent}\ \isavar{{\isasymTheta}}\ {\isacharparenleft}{\kern0pt}\isaconst{gmk{\isacharunderscore}{\kern0pt}per}\ {\isacharparenleft}{\kern0pt}\isaconst{gmsFin}\ {\isadigit{0}}{\isacharparenright}{\kern0pt}\ \isavar{{\isasymtau}}\ \isavar{{\isasymrho}}\ \isavar{z}\ \isavar{z{\isacharprime}{\kern0pt}}{\isacharparenright}{\kern0pt}{\isacharsemicolon}{\kern0pt}\ \isavar{ent}\ \isavar{{\isasymTheta}}\ {\isacharparenleft}{\kern0pt}\isavar{z}\ \isactrlbold N{\isacharparenright}{\kern0pt}{\isacharsemicolon}{\kern0pt}\ \isavar{ent}\ \isavar{{\isasymTheta}}\ {\isacharparenleft}{\kern0pt}\isavar{z{\isacharprime}{\kern0pt}}\ \isactrlbold N{\isacharparenright}{\kern0pt}{\isacharsemicolon}{\kern0pt}\ \isaconst{wft}\ \isavar{c}{\isasymrbrakk}\ {\isasymLongrightarrow}\ \isavar{ent}\ \isavar{{\isasymTheta}}\ \isavar{c}}%
}%
\SNIP{Hybrids-Paper-Statements:thm:gmk-holds-rimeq+1-0}{%
\isakeywordONE{thm}\isamarkupfalse%
\ gmk{\isacharunderscore}{\kern0pt}holds{\isacharunderscore}{\kern0pt}rimeq%
\isanewline%
}%
\SNIP{Hybrids-Paper-Statements:thm:gmk-holds-rimeq+1-1}{%
\isa{\isaconst{gmk{\isacharunderscore}{\kern0pt}host}\ \isavar{ent}\ \isavar{adm}\ {\isasymLongrightarrow}\ \isaconst{rim{\isacharunderscore}{\kern0pt}host{\isachardot}{\kern0pt}rim{\isacharunderscore}{\kern0pt}holds}\ \isavar{ent}\ \isavar{adm}\ \isaconst{rim{\isacharunderscore}{\kern0pt}impR}\ {\isacharequal}{\kern0pt}\ \isaconst{gmk{\isacharunderscore}{\kern0pt}host{\isachardot}{\kern0pt}gmk{\isacharunderscore}{\kern0pt}holds}\ \isavar{ent}\ \isavar{adm}}%
}%
\SNIP{Hybrids-Paper-Statements:thm:gmk-sE-D+1-0}{%
\isakeywordONE{thm}\isamarkupfalse%
\ gmk{\isacharunderscore}{\kern0pt}sE{\isacharunderscore}{\kern0pt}D%
\isanewline%
}%
\SNIP{Hybrids-Paper-Statements:thm:gmk-sE-D+1-1}{%
\isa{{\isasymlbrakk}\isaconst{gmk{\isacharunderscore}{\kern0pt}host}\ \isavar{ent}\ \isavar{adm}{\isacharsemicolon}{\kern0pt}\ \isaconst{gmk{\isacharunderscore}{\kern0pt}host{\isachardot}{\kern0pt}gmk{\isacharunderscore}{\kern0pt}sE}\ \isavar{ent}\ \isavar{adm}\ \isavar{{\isasymDelta}}\ \isavar{a}\ \isavar{X}{\isacharsemicolon}{\kern0pt}\ \isaconst{gmk{\isacharunderscore}{\kern0pt}host{\isachardot}{\kern0pt}gmk{\isacharunderscore}{\kern0pt}Rel}\ \isavar{ent}\ \isavar{{\isasymTheta}}\ \isavar{{\isasymDelta}}\ \isavar{{\isasymtau}}\ \isavar{{\isasymrho}}\ \isavar{{\isasymtau}{\isacharprime}{\kern0pt}}\ \isavar{{\isasymrho}{\isacharprime}{\kern0pt}}{\isasymrbrakk}\ {\isasymLongrightarrow}\ \isavar{ent}\ \isavar{{\isasymTheta}}\ {\isacharparenleft}{\kern0pt}\isaconst{gmk{\isacharunderscore}{\kern0pt}per}\ \isavar{X}\ \isavar{{\isasymtau}}\ \isavar{{\isasymrho}}\ {\isacharparenleft}{\kern0pt}\isaconst{rga{\isachardot}{\kern0pt}gmkC}\ {\isacharparenleft}{\kern0pt}\isaconst{gms{\isacharunderscore}{\kern0pt}subO}\ \isavar{{\isasymtau}}\ \isavar{a}{\isacharparenright}{\kern0pt}\ \isavar{{\isasymrho}}{\isacharparenright}{\kern0pt}\ {\isacharparenleft}{\kern0pt}\isaconst{rga{\isachardot}{\kern0pt}gmkC}\ {\isacharparenleft}{\kern0pt}\isaconst{gms{\isacharunderscore}{\kern0pt}subO}\ \isavar{{\isasymtau}{\isacharprime}{\kern0pt}}\ \isavar{a}{\isacharparenright}{\kern0pt}\ \isavar{{\isasymrho}{\isacharprime}{\kern0pt}}{\isacharparenright}{\kern0pt}{\isacharparenright}{\kern0pt}}%
}%
\SNIP{Hybrids-Paper-Statements:thm:gmk-sE-T+1-0}{%
\isakeywordONE{thm}\isamarkupfalse%
\ gmk{\isacharunderscore}{\kern0pt}sE{\isacharunderscore}{\kern0pt}T%
\isanewline%
}%
\SNIP{Hybrids-Paper-Statements:thm:gmk-sE-T+1-1}{%
\isa{{\isasymlbrakk}\isaconst{gmk{\isacharunderscore}{\kern0pt}host}\ \isavar{ent}\ \isavar{adm}{\isacharsemicolon}{\kern0pt}\ \isaconst{gmk{\isacharunderscore}{\kern0pt}host{\isachardot}{\kern0pt}gmk{\isacharunderscore}{\kern0pt}sE}\ \isavar{ent}\ \isavar{adm}\ \isavar{{\isasymDelta}}\ \isavar{a}\ \isavar{X}{\isasymrbrakk}\ {\isasymLongrightarrow}\ \isaconst{gmk{\isacharunderscore}{\kern0pt}host{\isachardot}{\kern0pt}gmk{\isacharunderscore}{\kern0pt}sT}\ \isavar{ent}\ \isavar{adm}\ \isavar{{\isasymDelta}}\ \isavar{X}}%
}%
\SNIP{Hybrids-Paper-Statements:thm:gmk-sT-KT+1-0}{%
\isakeywordONE{thm}\isamarkupfalse%
\ gmk{\isacharunderscore}{\kern0pt}sT{\isacharunderscore}{\kern0pt}KT%
\isanewline%
}%
\SNIP{Hybrids-Paper-Statements:thm:gmk-sT-KT+1-1}{%
\isa{{\isasymlbrakk}\isaconst{gmk{\isacharunderscore}{\kern0pt}host}\ \isavar{ent}\ \isavar{adm}{\isacharsemicolon}{\kern0pt}\ \isaconst{gmk{\isacharunderscore}{\kern0pt}host{\isachardot}{\kern0pt}gmk{\isacharunderscore}{\kern0pt}sT}\ \isavar{ent}\ \isavar{adm}\ \isavar{{\isasymDelta}}\ \isavar{X}{\isasymrbrakk}\ {\isasymLongrightarrow}\ \isaconst{gmk{\isacharunderscore}{\kern0pt}host{\isachardot}{\kern0pt}gmk{\isacharunderscore}{\kern0pt}KT}\ \isavar{ent}\ \isavar{adm}\ \isavar{{\isasymDelta}}\ \isavar{X}}%
}%
\SNIP{Hybrids-Paper-Statements:thm:gmk-soundG+1-0}{%
\isakeywordONE{thm}\isamarkupfalse%
\ gmk{\isacharunderscore}{\kern0pt}soundG%
\isanewline%
}%
\SNIP{Hybrids-Paper-Statements:thm:gmk-soundG+1-1}{%
\isa{{\isasymlbrakk}\isaconst{gmk{\isacharunderscore}{\kern0pt}host}\ \isavar{ent}\ \isavar{adm}{\isacharsemicolon}{\kern0pt}\ {\isasymAnd}\isabound{A}{\isachardot}{\kern0pt}\ \isavar{jA}\ \isabound{A}\ {\isasymLongrightarrow}\ \isavar{adm}\ {\isacharparenleft}{\kern0pt}\isaconst{gms{\isacharunderscore}{\kern0pt}erT}\ \isabound{A}{\isacharparenright}{\kern0pt}{\isacharsemicolon}{\kern0pt}\ \isaconst{gml{\isacharunderscore}{\kern0pt}derGF}\ \isavar{jA}\ \isavar{n}\ \isavar{J}{\isacharsemicolon}{\kern0pt}\ \isaconst{gmk{\isacharunderscore}{\kern0pt}vctxGF}\ \isavar{jA}\ \isavar{n}\ {\isacharparenleft}{\kern0pt}\isaconst{gms{\isacharunderscore}{\kern0pt}gml{\isacharunderscore}{\kern0pt}ctx}\ \isavar{J}{\isacharparenright}{\kern0pt}{\isasymrbrakk}\ {\isasymLongrightarrow}\ \isaconst{gmk{\isacharunderscore}{\kern0pt}host{\isachardot}{\kern0pt}gmk{\isacharunderscore}{\kern0pt}holds}\ \isavar{ent}\ \isavar{adm}\ \isavar{J}}%
}%
\SNIP{Hybrids-Paper-Statements:thm:rim-host-R+1-0}{%
\isakeywordONE{thm}\isamarkupfalse%
\ rim{\isacharunderscore}{\kern0pt}host{\isacharunderscore}{\kern0pt}R%
\isanewline%
}%
\SNIP{Hybrids-Paper-Statements:thm:rim-host-R+1-1}{%
\isa{\isaconst{gmk{\isacharunderscore}{\kern0pt}host}\ \isavar{ent}\ \isavar{adm}\ {\isasymLongrightarrow}\ \isaconst{rim{\isacharunderscore}{\kern0pt}host}\ \isaconst{wft}\ \isaconst{hstep}\ \isavar{ent}\ \isavar{adm}\ \isaconst{rim{\isacharunderscore}{\kern0pt}impR}}%
}%
\SNIP{Hybrids-Paper-Statements:context:gmk-srcG+1-0}{%
\isakeywordONE{context}\isamarkupfalse%
\ gmk{\isacharunderscore}{\kern0pt}srcG%
}%
\SNIP{Hybrids-Paper-Statements:thm:gmk-srcG-iCtx+1-0}{%
\isakeywordONE{thm}\isamarkupfalse%
\ gmk{\isacharunderscore}{\kern0pt}srcG{\isacharunderscore}{\kern0pt}iCtx%
\isanewline%
}%
\SNIP{Hybrids-Paper-Statements:thm:gmk-srcG-iCtx+1-1}{%
\isa{{\isasymlbrakk}\isaconst{gmk{\isacharunderscore}{\kern0pt}srcG}\ \isavar{sC}\ \isavar{sT}\ \isavar{sTE}\ \isavar{sE}\ \isavar{sEE}\ \isavar{sExt}\ \isavar{sEmp}\ \isavar{stT}\ \isavar{stO}\ \isavar{sVr}\ \isavar{eT}\ \isavar{eO}\ \isavar{tPi}\ \isavar{tLam}\ \isavar{tApp}\ \isavar{tAdm}\ \isavar{jAdm}\ \isavar{tSig}\ \isavar{tPair}\ \isavar{tE}\ \isavar{tPlus}\ \isavar{tInl}\ \isavar{tInr}\ \isavar{tD}\ \isavar{tId}\ \isavar{tRefl}\ \isavar{tFin}\ \isavar{tFinEl}\ \isavar{tFinRec}\ \isavar{tNat}\ \isavar{tZero}\ \isavar{tSuc}\ \isavar{tRec}{\isacharsemicolon}{\kern0pt}\ \isaconst{gmk{\isacharunderscore}{\kern0pt}vctxGF}\ \isavar{jAdm}\ \isavar{n}\ \isavar{{\isasymGamma}}{\isasymrbrakk}\ {\isasymLongrightarrow}\ \isaconst{gms{\isacharunderscore}{\kern0pt}psig{\isachardot}{\kern0pt}gms{\isacharunderscore}{\kern0pt}iCtx}\ \isavar{sC}\ \isavar{sT}\ \isavar{sTE}\ \isavar{sE}\ \isavar{sEE}\ \isavar{stT}\ \isavar{eT}\ \isavar{{\isasymGamma}}}%
}%
\SNIP{Hybrids-Paper-Statements:thm:gmk-srcG-read+1-0}{%
\isakeywordONE{thm}\isamarkupfalse%
\ gmk{\isacharunderscore}{\kern0pt}srcG{\isacharunderscore}{\kern0pt}read%
\isanewline%
}%
\SNIP{Hybrids-Paper-Statements:thm:gmk-srcG-read+1-1}{%
\isa{{\isasymlbrakk}\isaconst{gmk{\isacharunderscore}{\kern0pt}srcG}\ \isavar{sC}\ \isavar{sT}\ \isavar{sTE}\ \isavar{sE}\ \isavar{sEE}\ \isavar{sExt}\ \isavar{sEmp}\ \isavar{stT}\ \isavar{stO}\ \isavar{sVr}\ \isavar{eT}\ \isavar{eO}\ \isavar{tPi}\ \isavar{tLam}\ \isavar{tApp}\ \isavar{tAdm}\ \isavar{jAdm}\ \isavar{tSig}\ \isavar{tPair}\ \isavar{tE}\ \isavar{tPlus}\ \isavar{tInl}\ \isavar{tInr}\ \isavar{tD}\ \isavar{tId}\ \isavar{tRefl}\ \isavar{tFin}\ \isavar{tFinEl}\ \isavar{tFinRec}\ \isavar{tNat}\ \isavar{tZero}\ \isavar{tSuc}\ \isavar{tRec}{\isacharsemicolon}{\kern0pt}\ \isaconst{gml{\isacharunderscore}{\kern0pt}derGF}\ \isavar{jAdm}\ \isavar{n}\ \isavar{J}{\isacharsemicolon}{\kern0pt}\ \isaconst{gmk{\isacharunderscore}{\kern0pt}vctxGF}\ \isavar{jAdm}\ \isavar{n}\ {\isacharparenleft}{\kern0pt}\isaconst{gms{\isacharunderscore}{\kern0pt}gml{\isacharunderscore}{\kern0pt}ctx}\ \isavar{J}{\isacharparenright}{\kern0pt}{\isasymrbrakk}\ {\isasymLongrightarrow}\ \isaconst{gmk{\isacharunderscore}{\kern0pt}srcG{\isachardot}{\kern0pt}gmk{\isacharunderscore}{\kern0pt}readJ}\ \isavar{sC}\ \isavar{sT}\ \isavar{sTE}\ \isavar{sE}\ \isavar{sEE}\ \isavar{sExt}\ \isavar{sEmp}\ \isavar{stT}\ \isavar{eT}\ \isavar{eO}\ \isavar{J}}%
}%
\SNIP{Hybrids-Paper-Statements:thm:gmk-srcG-rulesG+1-0}{%
\isakeywordONE{thm}\isamarkupfalse%
\ gmk{\isacharunderscore}{\kern0pt}srcG{\isacharunderscore}{\kern0pt}rulesG%
\isanewline%
}%
\SNIP{Hybrids-Paper-Statements:thm:gmk-srcG-rulesG+1-1}{%
\isa{\isaconst{gmk{\isacharunderscore}{\kern0pt}srcG}\ \isavar{sC}\ \isavar{sT}\ \isavar{sTE}\ \isavar{sE}\ \isavar{sEE}\ \isavar{sExt}\ \isavar{sEmp}\ \isavar{stT}\ \isavar{stO}\ \isavar{sVr}\ \isavar{eT}\ \isavar{eO}\ \isavar{tPi}\ \isavar{tLam}\ \isavar{tApp}\ \isavar{tAdm}\ \isavar{jAdm}\ \isavar{tSig}\ \isavar{tPair}\ \isavar{tE}\ \isavar{tPlus}\ \isavar{tInl}\ \isavar{tInr}\ \isavar{tD}\ \isavar{tId}\ \isavar{tRefl}\ \isavar{tFin}\ \isavar{tFinEl}\ \isavar{tFinRec}\ \isavar{tNat}\ \isavar{tZero}\ \isavar{tSuc}\ \isavar{tRec}\ {\isasymLongrightarrow}\ \isaconst{gml{\isacharunderscore}{\kern0pt}rulesG}\ \isavar{jAdm}\ {\isacharparenleft}{\kern0pt}\isaconst{gms{\isacharunderscore}{\kern0pt}psig{\isachardot}{\kern0pt}gms{\isacharunderscore}{\kern0pt}iTy}\ \isavar{sC}\ \isavar{sT}\ \isavar{sTE}\ \isavar{sE}\ \isavar{sEE}\ \isavar{stT}\ \isavar{eT}{\isacharparenright}{\kern0pt}\ {\isacharparenleft}{\kern0pt}\isaconst{gms{\isacharunderscore}{\kern0pt}psig{\isachardot}{\kern0pt}gms{\isacharunderscore}{\kern0pt}iTyEq}\ \isavar{sC}\ \isavar{sT}\ \isavar{sTE}\ \isavar{sE}\ \isavar{sEE}\ \isavar{stT}\ \isavar{eT}{\isacharparenright}{\kern0pt}\ {\isacharparenleft}{\kern0pt}\isaconst{gms{\isacharunderscore}{\kern0pt}psig{\isachardot}{\kern0pt}gms{\isacharunderscore}{\kern0pt}iEl}\ \isavar{sC}\ \isavar{sT}\ \isavar{sTE}\ \isavar{sE}\ \isavar{sEE}\ \isavar{stT}\ \isavar{stO}\ \isavar{eT}\ \isavar{eO}{\isacharparenright}{\kern0pt}\ {\isacharparenleft}{\kern0pt}\isaconst{gms{\isacharunderscore}{\kern0pt}psig{\isachardot}{\kern0pt}gms{\isacharunderscore}{\kern0pt}iElEq}\ \isavar{sC}\ \isavar{sT}\ \isavar{sTE}\ \isavar{sE}\ \isavar{sEE}\ \isavar{stT}\ \isavar{stO}\ \isavar{eT}\ \isavar{eO}{\isacharparenright}{\kern0pt}\ {\isacharparenleft}{\kern0pt}\isaconst{gms{\isacharunderscore}{\kern0pt}psig{\isachardot}{\kern0pt}gms{\isacharunderscore}{\kern0pt}iMor}\ \isavar{sC}\ \isavar{sT}\ \isavar{sE}\ \isavar{sEE}\ \isavar{stT}\ \isavar{stO}\ \isavar{eT}\ \isavar{eO}{\isacharparenright}{\kern0pt}}%
}%
\SNIP{Hybrids-Paper-Statements:context:gml-nat+3-0}{%
\isakeywordONE{context}\isamarkupfalse%
\ gml{\isacharunderscore}{\kern0pt}nat%
}%
\SNIP{Hybrids-Paper-Statements:thm:gml-N-ind+1-0}{%
\isakeywordONE{thm}\isamarkupfalse%
\ gml{\isacharunderscore}{\kern0pt}N{\isacharunderscore}{\kern0pt}ind%
\isanewline%
}%
\SNIP{Hybrids-Paper-Statements:thm:gml-N-ind+1-1}{%
\isa{{\isasymlbrakk}\isaconst{gml{\isacharunderscore}{\kern0pt}nat}\ \isavar{sS}\ \isavar{sEq}\ \isavar{sMem}\ \isavar{sAll}\ \isavar{W}\ \isavar{HS}\ \isavar{ent}\ \isavar{sEmp}\ \isavar{sPair}\ \isavar{sUni}\ \isavar{sPow}\ \isavar{sSep}\ \isavar{sRep}\ \isavar{sOmg}{\isacharsemicolon}{\kern0pt}\ \isaconst{wfcW}\ \isavar{W}\ \isavar{{\isasymDelta}}{\isacharsemicolon}{\kern0pt}\ \isavar{W}\ \isavar{P}{\isacharsemicolon}{\kern0pt}\ {\isasymAnd}\isabound{{\isasymDelta}{\isacharprime}{\kern0pt}}\ \isabound{x}{\isachardot}{\kern0pt}\ {\isasymlbrakk}\isaconst{wfcW}\ \isavar{W}\ \isabound{{\isasymDelta}{\isacharprime}{\kern0pt}}{\isacharsemicolon}{\kern0pt}\ {\isasymAnd}\isabound{{\isasymphi}}{\isachardot}{\kern0pt}\ \isavar{ent}\ \isavar{{\isasymDelta}}\ \isabound{{\isasymphi}}\ {\isasymLongrightarrow}\ \isavar{ent}\ \isabound{{\isasymDelta}{\isacharprime}{\kern0pt}}\ \isabound{{\isasymphi}}{\isacharsemicolon}{\kern0pt}\ \isavar{ent}\ \isabound{{\isasymDelta}{\isacharprime}{\kern0pt}}\ {\isacharparenleft}{\kern0pt}\isavar{sS}\ \isabound{x}{\isacharparenright}{\kern0pt}{\isacharsemicolon}{\kern0pt}\ \isavar{ent}\ \isabound{{\isasymDelta}{\isacharprime}{\kern0pt}}\ {\isacharparenleft}{\kern0pt}\isavar{sMem}\ \isabound{x}\ {\isacharparenleft}{\kern0pt}\isaconst{gml{\isacharunderscore}{\kern0pt}nat{\isachardot}{\kern0pt}gml{\isacharunderscore}{\kern0pt}N}\ \isavar{sMem}\ \isavar{sAll}\ \isavar{sEmp}\ \isavar{sPair}\ \isavar{sUni}\ \isavar{sPow}\ \isavar{sSep}\ \isavar{sOmg}{\isacharparenright}{\kern0pt}{\isacharparenright}{\kern0pt}{\isasymrbrakk}\ {\isasymLongrightarrow}\ \isavar{ent}\ \isabound{{\isasymDelta}{\isacharprime}{\kern0pt}}\ {\isacharparenleft}{\kern0pt}\isaconst{bsub}\ \isabound{x}\ \isavar{P}\ \isactrlbold B{\isacharparenright}{\kern0pt}{\isacharsemicolon}{\kern0pt}\ \isavar{ent}\ \isavar{{\isasymDelta}}\ {\isacharparenleft}{\kern0pt}\isaconst{bsub}\ \isavar{sEmp}\ \isavar{P}{\isacharparenright}{\kern0pt}{\isacharsemicolon}{\kern0pt}\ {\isasymAnd}\isabound{{\isasymDelta}{\isacharprime}{\kern0pt}}\ \isabound{x}{\isachardot}{\kern0pt}\ {\isasymlbrakk}\isaconst{wfcW}\ \isavar{W}\ \isabound{{\isasymDelta}{\isacharprime}{\kern0pt}}{\isacharsemicolon}{\kern0pt}\ {\isasymAnd}\isabound{{\isasymphi}}{\isachardot}{\kern0pt}\ \isavar{ent}\ \isavar{{\isasymDelta}}\ \isabound{{\isasymphi}}\ {\isasymLongrightarrow}\ \isavar{ent}\ \isabound{{\isasymDelta}{\isacharprime}{\kern0pt}}\ \isabound{{\isasymphi}}{\isacharsemicolon}{\kern0pt}\ \isavar{ent}\ \isabound{{\isasymDelta}{\isacharprime}{\kern0pt}}\ {\isacharparenleft}{\kern0pt}\isavar{sS}\ \isabound{x}{\isacharparenright}{\kern0pt}{\isacharsemicolon}{\kern0pt}\ \isavar{ent}\ \isabound{{\isasymDelta}{\isacharprime}{\kern0pt}}\ {\isacharparenleft}{\kern0pt}\isavar{sMem}\ \isabound{x}\ {\isacharparenleft}{\kern0pt}\isaconst{gml{\isacharunderscore}{\kern0pt}nat{\isachardot}{\kern0pt}gml{\isacharunderscore}{\kern0pt}N}\ \isavar{sMem}\ \isavar{sAll}\ \isavar{sEmp}\ \isavar{sPair}\ \isavar{sUni}\ \isavar{sPow}\ \isavar{sSep}\ \isavar{sOmg}{\isacharparenright}{\kern0pt}{\isacharparenright}{\kern0pt}{\isacharsemicolon}{\kern0pt}\ \isavar{ent}\ \isabound{{\isasymDelta}{\isacharprime}{\kern0pt}}\ {\isacharparenleft}{\kern0pt}\isaconst{bsub}\ \isabound{x}\ \isavar{P}{\isacharparenright}{\kern0pt}{\isasymrbrakk}\ {\isasymLongrightarrow}\ \isavar{ent}\ \isabound{{\isasymDelta}{\isacharprime}{\kern0pt}}\ {\isacharparenleft}{\kern0pt}\isaconst{bsub}\ {\isacharparenleft}{\kern0pt}\isaconst{gml{\isacharunderscore}{\kern0pt}pib{\isachardot}{\kern0pt}gml{\isacharunderscore}{\kern0pt}suc}\ \isavar{sPair}\ \isavar{sUni}\ \isabound{x}{\isacharparenright}{\kern0pt}\ \isavar{P}{\isacharparenright}{\kern0pt}{\isacharsemicolon}{\kern0pt}\ \isavar{ent}\ \isavar{{\isasymDelta}}\ {\isacharparenleft}{\kern0pt}\isavar{sMem}\ \isavar{n}\ {\isacharparenleft}{\kern0pt}\isaconst{gml{\isacharunderscore}{\kern0pt}nat{\isachardot}{\kern0pt}gml{\isacharunderscore}{\kern0pt}N}\ \isavar{sMem}\ \isavar{sAll}\ \isavar{sEmp}\ \isavar{sPair}\ \isavar{sUni}\ \isavar{sPow}\ \isavar{sSep}\ \isavar{sOmg}{\isacharparenright}{\kern0pt}{\isacharparenright}{\kern0pt}{\isasymrbrakk}\ {\isasymLongrightarrow}\ \isavar{ent}\ \isavar{{\isasymDelta}}\ {\isacharparenleft}{\kern0pt}\isaconst{bsub}\ \isavar{n}\ \isavar{P}{\isacharparenright}{\kern0pt}}%
}%
\SNIP{Hybrids-Paper-Statements:thm:gml-R-ex+1-0}{%
\isakeywordONE{thm}\isamarkupfalse%
\ gml{\isacharunderscore}{\kern0pt}R{\isacharunderscore}{\kern0pt}ex%
\isanewline%
}%
\SNIP{Hybrids-Paper-Statements:thm:gml-R-ex+1-1}{%
\isa{{\isasymlbrakk}\isaconst{gml{\isacharunderscore}{\kern0pt}nat}\ \isavar{sS}\ \isavar{sEq}\ \isavar{sMem}\ \isavar{sAll}\ \isavar{W}\ \isavar{HS}\ \isavar{ent}\ \isavar{sEmp}\ \isavar{sPair}\ \isavar{sUni}\ \isavar{sPow}\ \isavar{sSep}\ \isavar{sRep}\ \isavar{sOmg}{\isacharsemicolon}{\kern0pt}\ \isaconst{wfcW}\ \isavar{W}\ \isavar{{\isasymDelta}}{\isacharsemicolon}{\kern0pt}\ \isavar{ent}\ \isavar{{\isasymDelta}}\ {\isacharparenleft}{\kern0pt}\isavar{sS}\ \isavar{F}{\isacharparenright}{\kern0pt}{\isacharsemicolon}{\kern0pt}\ \isavar{ent}\ \isavar{{\isasymDelta}}\ {\isacharparenleft}{\kern0pt}\isavar{sS}\ \isavar{z}{\isacharparenright}{\kern0pt}{\isacharsemicolon}{\kern0pt}\ \isavar{ent}\ \isavar{{\isasymDelta}}\ {\isacharparenleft}{\kern0pt}\isavar{sS}\ \isavar{G}{\isacharparenright}{\kern0pt}{\isacharsemicolon}{\kern0pt}\ \isavar{ent}\ \isavar{{\isasymDelta}}\ {\isacharparenleft}{\kern0pt}\isavar{sMem}\ \isavar{z}\ {\isacharparenleft}{\kern0pt}\isaconst{gml{\isacharunderscore}{\kern0pt}pib{\isachardot}{\kern0pt}gml{\isacharunderscore}{\kern0pt}app}\ \isavar{sMem}\ \isavar{sPair}\ \isavar{sUni}\ \isavar{sSep}\ \isavar{F}\ \isavar{sEmp}{\isacharparenright}{\kern0pt}{\isacharparenright}{\kern0pt}{\isacharsemicolon}{\kern0pt}\ {\isasymAnd}\isabound{{\isasymDelta}{\isacharprime}{\kern0pt}}\ \isabound{m}\ \isabound{y}{\isachardot}{\kern0pt}\ {\isasymlbrakk}\isaconst{wfcW}\ \isavar{W}\ \isabound{{\isasymDelta}{\isacharprime}{\kern0pt}}{\isacharsemicolon}{\kern0pt}\ {\isasymAnd}\isabound{{\isasymphi}}{\isachardot}{\kern0pt}\ \isavar{ent}\ \isavar{{\isasymDelta}}\ \isabound{{\isasymphi}}\ {\isasymLongrightarrow}\ \isavar{ent}\ \isabound{{\isasymDelta}{\isacharprime}{\kern0pt}}\ \isabound{{\isasymphi}}{\isacharsemicolon}{\kern0pt}\ \isavar{ent}\ \isabound{{\isasymDelta}{\isacharprime}{\kern0pt}}\ {\isacharparenleft}{\kern0pt}\isavar{sMem}\ \isabound{m}\ {\isacharparenleft}{\kern0pt}\isaconst{gml{\isacharunderscore}{\kern0pt}nat{\isachardot}{\kern0pt}gml{\isacharunderscore}{\kern0pt}N}\ \isavar{sMem}\ \isavar{sAll}\ \isavar{sEmp}\ \isavar{sPair}\ \isavar{sUni}\ \isavar{sPow}\ \isavar{sSep}\ \isavar{sOmg}{\isacharparenright}{\kern0pt}{\isacharparenright}{\kern0pt}{\isacharsemicolon}{\kern0pt}\ \isavar{ent}\ \isabound{{\isasymDelta}{\isacharprime}{\kern0pt}}\ {\isacharparenleft}{\kern0pt}\isavar{sMem}\ \isabound{y}\ {\isacharparenleft}{\kern0pt}\isaconst{gml{\isacharunderscore}{\kern0pt}pib{\isachardot}{\kern0pt}gml{\isacharunderscore}{\kern0pt}app}\ \isavar{sMem}\ \isavar{sPair}\ \isavar{sUni}\ \isavar{sSep}\ \isavar{F}\ \isabound{m}{\isacharparenright}{\kern0pt}{\isacharparenright}{\kern0pt}{\isasymrbrakk}\ {\isasymLongrightarrow}\ \isavar{ent}\ \isabound{{\isasymDelta}{\isacharprime}{\kern0pt}}\ {\isacharparenleft}{\kern0pt}\isavar{sMem}\ {\isacharparenleft}{\kern0pt}\isaconst{gml{\isacharunderscore}{\kern0pt}pib{\isachardot}{\kern0pt}gml{\isacharunderscore}{\kern0pt}app}\ \isavar{sMem}\ \isavar{sPair}\ \isavar{sUni}\ \isavar{sSep}\ {\isacharparenleft}{\kern0pt}\isaconst{gml{\isacharunderscore}{\kern0pt}pib{\isachardot}{\kern0pt}gml{\isacharunderscore}{\kern0pt}app}\ \isavar{sMem}\ \isavar{sPair}\ \isavar{sUni}\ \isavar{sSep}\ \isavar{G}\ \isabound{m}{\isacharparenright}{\kern0pt}\ \isabound{y}{\isacharparenright}{\kern0pt}\ {\isacharparenleft}{\kern0pt}\isaconst{gml{\isacharunderscore}{\kern0pt}pib{\isachardot}{\kern0pt}gml{\isacharunderscore}{\kern0pt}app}\ \isavar{sMem}\ \isavar{sPair}\ \isavar{sUni}\ \isavar{sSep}\ \isavar{F}\ {\isacharparenleft}{\kern0pt}\isaconst{gml{\isacharunderscore}{\kern0pt}pib{\isachardot}{\kern0pt}gml{\isacharunderscore}{\kern0pt}suc}\ \isavar{sPair}\ \isavar{sUni}\ \isabound{m}{\isacharparenright}{\kern0pt}{\isacharparenright}{\kern0pt}{\isacharparenright}{\kern0pt}{\isacharsemicolon}{\kern0pt}\ \isaconst{wfcW}\ \isavar{W}\ \isavar{{\isasymDelta}{\isadigit{1}}{\isachardot}{\kern0pt}{\isadigit{0}}}{\isacharsemicolon}{\kern0pt}\ {\isasymAnd}\isabound{{\isasymphi}}{\isachardot}{\kern0pt}\ \isavar{ent}\ \isavar{{\isasymDelta}}\ \isabound{{\isasymphi}}\ {\isasymLongrightarrow}\ \isavar{ent}\ \isavar{{\isasymDelta}{\isadigit{1}}{\isachardot}{\kern0pt}{\isadigit{0}}}\ \isabound{{\isasymphi}}{\isacharsemicolon}{\kern0pt}\ \isavar{ent}\ \isavar{{\isasymDelta}{\isadigit{1}}{\isachardot}{\kern0pt}{\isadigit{0}}}\ {\isacharparenleft}{\kern0pt}\isavar{sMem}\ \isavar{n}\ {\isacharparenleft}{\kern0pt}\isaconst{gml{\isacharunderscore}{\kern0pt}nat{\isachardot}{\kern0pt}gml{\isacharunderscore}{\kern0pt}N}\ \isavar{sMem}\ \isavar{sAll}\ \isavar{sEmp}\ \isavar{sPair}\ \isavar{sUni}\ \isavar{sPow}\ \isavar{sSep}\ \isavar{sOmg}{\isacharparenright}{\kern0pt}{\isacharparenright}{\kern0pt}{\isasymrbrakk}\ {\isasymLongrightarrow}\ \isavar{ent}\ \isavar{{\isasymDelta}{\isadigit{1}}{\isachardot}{\kern0pt}{\isadigit{0}}}\ {\isacharparenleft}{\kern0pt}\isaconst{gml{\isacharunderscore}{\kern0pt}nat{\isachardot}{\kern0pt}gml{\isacharunderscore}{\kern0pt}hasv}\ \isavar{sMem}\ \isavar{sAll}\ \isavar{sPair}\ \isavar{sUni}\ \isavar{sSep}\ \isavar{F}\ {\isacharparenleft}{\kern0pt}\isaconst{gml{\isacharunderscore}{\kern0pt}nat{\isachardot}{\kern0pt}gml{\isacharunderscore}{\kern0pt}R}\ \isavar{sMem}\ \isavar{sAll}\ \isavar{sEmp}\ \isavar{sPair}\ \isavar{sUni}\ \isavar{sPow}\ \isavar{sSep}\ \isavar{sRep}\ \isavar{sOmg}\ \isavar{F}\ \isavar{z}\ \isavar{G}{\isacharparenright}{\kern0pt}\ \isavar{n}{\isacharparenright}{\kern0pt}}%
}%
\SNIP{Hybrids-Paper-Statements:thm:gml-R-pi+1-0}{%
\isakeywordONE{thm}\isamarkupfalse%
\ gml{\isacharunderscore}{\kern0pt}R{\isacharunderscore}{\kern0pt}pi%
\isanewline%
}%
\SNIP{Hybrids-Paper-Statements:thm:gml-R-pi+1-1}{%
\isa{{\isasymlbrakk}\isaconst{gml{\isacharunderscore}{\kern0pt}nat}\ \isavar{sS}\ \isavar{sEq}\ \isavar{sMem}\ \isavar{sAll}\ \isavar{W}\ \isavar{HS}\ \isavar{ent}\ \isavar{sEmp}\ \isavar{sPair}\ \isavar{sUni}\ \isavar{sPow}\ \isavar{sSep}\ \isavar{sRep}\ \isavar{sOmg}{\isacharsemicolon}{\kern0pt}\ \isaconst{wfcW}\ \isavar{W}\ \isavar{{\isasymDelta}}{\isacharsemicolon}{\kern0pt}\ \isavar{ent}\ \isavar{{\isasymDelta}}\ {\isacharparenleft}{\kern0pt}\isavar{sS}\ \isavar{F}{\isacharparenright}{\kern0pt}{\isacharsemicolon}{\kern0pt}\ \isavar{ent}\ \isavar{{\isasymDelta}}\ {\isacharparenleft}{\kern0pt}\isavar{sS}\ \isavar{z}{\isacharparenright}{\kern0pt}{\isacharsemicolon}{\kern0pt}\ \isavar{ent}\ \isavar{{\isasymDelta}}\ {\isacharparenleft}{\kern0pt}\isavar{sS}\ \isavar{G}{\isacharparenright}{\kern0pt}{\isacharsemicolon}{\kern0pt}\ \isavar{ent}\ \isavar{{\isasymDelta}}\ {\isacharparenleft}{\kern0pt}\isavar{sMem}\ \isavar{z}\ {\isacharparenleft}{\kern0pt}\isaconst{gml{\isacharunderscore}{\kern0pt}pib{\isachardot}{\kern0pt}gml{\isacharunderscore}{\kern0pt}app}\ \isavar{sMem}\ \isavar{sPair}\ \isavar{sUni}\ \isavar{sSep}\ \isavar{F}\ \isavar{sEmp}{\isacharparenright}{\kern0pt}{\isacharparenright}{\kern0pt}{\isacharsemicolon}{\kern0pt}\ {\isasymAnd}\isabound{{\isasymDelta}{\isacharprime}{\kern0pt}}\ \isabound{m}\ \isabound{y}{\isachardot}{\kern0pt}\ {\isasymlbrakk}\isaconst{wfcW}\ \isavar{W}\ \isabound{{\isasymDelta}{\isacharprime}{\kern0pt}}{\isacharsemicolon}{\kern0pt}\ {\isasymAnd}\isabound{{\isasymphi}}{\isachardot}{\kern0pt}\ \isavar{ent}\ \isavar{{\isasymDelta}}\ \isabound{{\isasymphi}}\ {\isasymLongrightarrow}\ \isavar{ent}\ \isabound{{\isasymDelta}{\isacharprime}{\kern0pt}}\ \isabound{{\isasymphi}}{\isacharsemicolon}{\kern0pt}\ \isavar{ent}\ \isabound{{\isasymDelta}{\isacharprime}{\kern0pt}}\ {\isacharparenleft}{\kern0pt}\isavar{sMem}\ \isabound{m}\ {\isacharparenleft}{\kern0pt}\isaconst{gml{\isacharunderscore}{\kern0pt}nat{\isachardot}{\kern0pt}gml{\isacharunderscore}{\kern0pt}N}\ \isavar{sMem}\ \isavar{sAll}\ \isavar{sEmp}\ \isavar{sPair}\ \isavar{sUni}\ \isavar{sPow}\ \isavar{sSep}\ \isavar{sOmg}{\isacharparenright}{\kern0pt}{\isacharparenright}{\kern0pt}{\isacharsemicolon}{\kern0pt}\ \isavar{ent}\ \isabound{{\isasymDelta}{\isacharprime}{\kern0pt}}\ {\isacharparenleft}{\kern0pt}\isavar{sMem}\ \isabound{y}\ {\isacharparenleft}{\kern0pt}\isaconst{gml{\isacharunderscore}{\kern0pt}pib{\isachardot}{\kern0pt}gml{\isacharunderscore}{\kern0pt}app}\ \isavar{sMem}\ \isavar{sPair}\ \isavar{sUni}\ \isavar{sSep}\ \isavar{F}\ \isabound{m}{\isacharparenright}{\kern0pt}{\isacharparenright}{\kern0pt}{\isasymrbrakk}\ {\isasymLongrightarrow}\ \isavar{ent}\ \isabound{{\isasymDelta}{\isacharprime}{\kern0pt}}\ {\isacharparenleft}{\kern0pt}\isavar{sMem}\ {\isacharparenleft}{\kern0pt}\isaconst{gml{\isacharunderscore}{\kern0pt}pib{\isachardot}{\kern0pt}gml{\isacharunderscore}{\kern0pt}app}\ \isavar{sMem}\ \isavar{sPair}\ \isavar{sUni}\ \isavar{sSep}\ {\isacharparenleft}{\kern0pt}\isaconst{gml{\isacharunderscore}{\kern0pt}pib{\isachardot}{\kern0pt}gml{\isacharunderscore}{\kern0pt}app}\ \isavar{sMem}\ \isavar{sPair}\ \isavar{sUni}\ \isavar{sSep}\ \isavar{G}\ \isabound{m}{\isacharparenright}{\kern0pt}\ \isabound{y}{\isacharparenright}{\kern0pt}\ {\isacharparenleft}{\kern0pt}\isaconst{gml{\isacharunderscore}{\kern0pt}pib{\isachardot}{\kern0pt}gml{\isacharunderscore}{\kern0pt}app}\ \isavar{sMem}\ \isavar{sPair}\ \isavar{sUni}\ \isavar{sSep}\ \isavar{F}\ {\isacharparenleft}{\kern0pt}\isaconst{gml{\isacharunderscore}{\kern0pt}pib{\isachardot}{\kern0pt}gml{\isacharunderscore}{\kern0pt}suc}\ \isavar{sPair}\ \isavar{sUni}\ \isabound{m}{\isacharparenright}{\kern0pt}{\isacharparenright}{\kern0pt}{\isacharparenright}{\kern0pt}{\isasymrbrakk}\ {\isasymLongrightarrow}\ \isavar{ent}\ \isavar{{\isasymDelta}}\ {\isacharparenleft}{\kern0pt}\isavar{sMem}\ {\isacharparenleft}{\kern0pt}\isaconst{gml{\isacharunderscore}{\kern0pt}nat{\isachardot}{\kern0pt}gml{\isacharunderscore}{\kern0pt}R}\ \isavar{sMem}\ \isavar{sAll}\ \isavar{sEmp}\ \isavar{sPair}\ \isavar{sUni}\ \isavar{sPow}\ \isavar{sSep}\ \isavar{sRep}\ \isavar{sOmg}\ \isavar{F}\ \isavar{z}\ \isavar{G}{\isacharparenright}{\kern0pt}\ {\isacharparenleft}{\kern0pt}\isaconst{gml{\isacharunderscore}{\kern0pt}pib{\isachardot}{\kern0pt}gml{\isacharunderscore}{\kern0pt}pi}\ \isavar{sEq}\ \isavar{sMem}\ \isavar{sAll}\ \isavar{sPair}\ \isavar{sUni}\ \isavar{sPow}\ \isavar{sSep}\ \isavar{sRep}\ {\isacharparenleft}{\kern0pt}\isaconst{gml{\isacharunderscore}{\kern0pt}nat{\isachardot}{\kern0pt}gml{\isacharunderscore}{\kern0pt}N}\ \isavar{sMem}\ \isavar{sAll}\ \isavar{sEmp}\ \isavar{sPair}\ \isavar{sUni}\ \isavar{sPow}\ \isavar{sSep}\ \isavar{sOmg}{\isacharparenright}{\kern0pt}\ {\isacharparenleft}{\kern0pt}\isaconst{gml{\isacharunderscore}{\kern0pt}nat{\isachardot}{\kern0pt}gml{\isacharunderscore}{\kern0pt}fam}\ \isavar{sMem}\ \isavar{sPair}\ \isavar{sUni}\ \isavar{sSep}\ \isavar{F}{\isacharparenright}{\kern0pt}{\isacharparenright}{\kern0pt}{\isacharparenright}{\kern0pt}}%
}%
\SNIP{Hybrids-Paper-Statements:thm:gml-R-un+1-0}{%
\isakeywordONE{thm}\isamarkupfalse%
\ gml{\isacharunderscore}{\kern0pt}R{\isacharunderscore}{\kern0pt}un%
\isanewline%
}%
\SNIP{Hybrids-Paper-Statements:thm:gml-R-un+1-1}{%
\isa{{\isasymlbrakk}\isaconst{gml{\isacharunderscore}{\kern0pt}nat}\ \isavar{sS}\ \isavar{sEq}\ \isavar{sMem}\ \isavar{sAll}\ \isavar{W}\ \isavar{HS}\ \isavar{ent}\ \isavar{sEmp}\ \isavar{sPair}\ \isavar{sUni}\ \isavar{sPow}\ \isavar{sSep}\ \isavar{sRep}\ \isavar{sOmg}{\isacharsemicolon}{\kern0pt}\ \isaconst{wfcW}\ \isavar{W}\ \isavar{{\isasymDelta}}{\isacharsemicolon}{\kern0pt}\ \isavar{ent}\ \isavar{{\isasymDelta}}\ {\isacharparenleft}{\kern0pt}\isavar{sS}\ \isavar{F}{\isacharparenright}{\kern0pt}{\isacharsemicolon}{\kern0pt}\ \isavar{ent}\ \isavar{{\isasymDelta}}\ {\isacharparenleft}{\kern0pt}\isavar{sS}\ \isavar{z}{\isacharparenright}{\kern0pt}{\isacharsemicolon}{\kern0pt}\ \isavar{ent}\ \isavar{{\isasymDelta}}\ {\isacharparenleft}{\kern0pt}\isavar{sS}\ \isavar{G}{\isacharparenright}{\kern0pt}{\isacharsemicolon}{\kern0pt}\ \isavar{ent}\ \isavar{{\isasymDelta}}\ {\isacharparenleft}{\kern0pt}\isavar{sMem}\ \isavar{z}\ {\isacharparenleft}{\kern0pt}\isaconst{gml{\isacharunderscore}{\kern0pt}pib{\isachardot}{\kern0pt}gml{\isacharunderscore}{\kern0pt}app}\ \isavar{sMem}\ \isavar{sPair}\ \isavar{sUni}\ \isavar{sSep}\ \isavar{F}\ \isavar{sEmp}{\isacharparenright}{\kern0pt}{\isacharparenright}{\kern0pt}{\isacharsemicolon}{\kern0pt}\ {\isasymAnd}\isabound{{\isasymDelta}{\isacharprime}{\kern0pt}}\ \isabound{m}\ \isabound{y}{\isachardot}{\kern0pt}\ {\isasymlbrakk}\isaconst{wfcW}\ \isavar{W}\ \isabound{{\isasymDelta}{\isacharprime}{\kern0pt}}{\isacharsemicolon}{\kern0pt}\ {\isasymAnd}\isabound{{\isasymphi}}{\isachardot}{\kern0pt}\ \isavar{ent}\ \isavar{{\isasymDelta}}\ \isabound{{\isasymphi}}\ {\isasymLongrightarrow}\ \isavar{ent}\ \isabound{{\isasymDelta}{\isacharprime}{\kern0pt}}\ \isabound{{\isasymphi}}{\isacharsemicolon}{\kern0pt}\ \isavar{ent}\ \isabound{{\isasymDelta}{\isacharprime}{\kern0pt}}\ {\isacharparenleft}{\kern0pt}\isavar{sMem}\ \isabound{m}\ {\isacharparenleft}{\kern0pt}\isaconst{gml{\isacharunderscore}{\kern0pt}nat{\isachardot}{\kern0pt}gml{\isacharunderscore}{\kern0pt}N}\ \isavar{sMem}\ \isavar{sAll}\ \isavar{sEmp}\ \isavar{sPair}\ \isavar{sUni}\ \isavar{sPow}\ \isavar{sSep}\ \isavar{sOmg}{\isacharparenright}{\kern0pt}{\isacharparenright}{\kern0pt}{\isacharsemicolon}{\kern0pt}\ \isavar{ent}\ \isabound{{\isasymDelta}{\isacharprime}{\kern0pt}}\ {\isacharparenleft}{\kern0pt}\isavar{sMem}\ \isabound{y}\ {\isacharparenleft}{\kern0pt}\isaconst{gml{\isacharunderscore}{\kern0pt}pib{\isachardot}{\kern0pt}gml{\isacharunderscore}{\kern0pt}app}\ \isavar{sMem}\ \isavar{sPair}\ \isavar{sUni}\ \isavar{sSep}\ \isavar{F}\ \isabound{m}{\isacharparenright}{\kern0pt}{\isacharparenright}{\kern0pt}{\isasymrbrakk}\ {\isasymLongrightarrow}\ \isavar{ent}\ \isabound{{\isasymDelta}{\isacharprime}{\kern0pt}}\ {\isacharparenleft}{\kern0pt}\isavar{sMem}\ {\isacharparenleft}{\kern0pt}\isaconst{gml{\isacharunderscore}{\kern0pt}pib{\isachardot}{\kern0pt}gml{\isacharunderscore}{\kern0pt}app}\ \isavar{sMem}\ \isavar{sPair}\ \isavar{sUni}\ \isavar{sSep}\ {\isacharparenleft}{\kern0pt}\isaconst{gml{\isacharunderscore}{\kern0pt}pib{\isachardot}{\kern0pt}gml{\isacharunderscore}{\kern0pt}app}\ \isavar{sMem}\ \isavar{sPair}\ \isavar{sUni}\ \isavar{sSep}\ \isavar{G}\ \isabound{m}{\isacharparenright}{\kern0pt}\ \isabound{y}{\isacharparenright}{\kern0pt}\ {\isacharparenleft}{\kern0pt}\isaconst{gml{\isacharunderscore}{\kern0pt}pib{\isachardot}{\kern0pt}gml{\isacharunderscore}{\kern0pt}app}\ \isavar{sMem}\ \isavar{sPair}\ \isavar{sUni}\ \isavar{sSep}\ \isavar{F}\ {\isacharparenleft}{\kern0pt}\isaconst{gml{\isacharunderscore}{\kern0pt}pib{\isachardot}{\kern0pt}gml{\isacharunderscore}{\kern0pt}suc}\ \isavar{sPair}\ \isavar{sUni}\ \isabound{m}{\isacharparenright}{\kern0pt}{\isacharparenright}{\kern0pt}{\isacharparenright}{\kern0pt}{\isacharsemicolon}{\kern0pt}\ \isaconst{wfcW}\ \isavar{W}\ \isavar{{\isasymDelta}{\isadigit{1}}{\isachardot}{\kern0pt}{\isadigit{0}}}{\isacharsemicolon}{\kern0pt}\ {\isasymAnd}\isabound{{\isasymphi}}{\isachardot}{\kern0pt}\ \isavar{ent}\ \isavar{{\isasymDelta}}\ \isabound{{\isasymphi}}\ {\isasymLongrightarrow}\ \isavar{ent}\ \isavar{{\isasymDelta}{\isadigit{1}}{\isachardot}{\kern0pt}{\isadigit{0}}}\ \isabound{{\isasymphi}}{\isacharsemicolon}{\kern0pt}\ \isavar{ent}\ \isavar{{\isasymDelta}{\isadigit{1}}{\isachardot}{\kern0pt}{\isadigit{0}}}\ {\isacharparenleft}{\kern0pt}\isavar{sMem}\ \isavar{n}\ {\isacharparenleft}{\kern0pt}\isaconst{gml{\isacharunderscore}{\kern0pt}nat{\isachardot}{\kern0pt}gml{\isacharunderscore}{\kern0pt}N}\ \isavar{sMem}\ \isavar{sAll}\ \isavar{sEmp}\ \isavar{sPair}\ \isavar{sUni}\ \isavar{sPow}\ \isavar{sSep}\ \isavar{sOmg}{\isacharparenright}{\kern0pt}{\isacharparenright}{\kern0pt}{\isasymrbrakk}\ {\isasymLongrightarrow}\ \isavar{ent}\ \isavar{{\isasymDelta}{\isadigit{1}}{\isachardot}{\kern0pt}{\isadigit{0}}}\ {\isacharparenleft}{\kern0pt}\isaconst{gml{\isacharunderscore}{\kern0pt}nat{\isachardot}{\kern0pt}gml{\isacharunderscore}{\kern0pt}un}\ \isavar{sEq}\ \isavar{sMem}\ \isavar{sAll}\ \isavar{sPair}\ \isavar{sUni}\ \isavar{sSep}\ \isavar{F}\ {\isacharparenleft}{\kern0pt}\isaconst{gml{\isacharunderscore}{\kern0pt}nat{\isachardot}{\kern0pt}gml{\isacharunderscore}{\kern0pt}R}\ \isavar{sMem}\ \isavar{sAll}\ \isavar{sEmp}\ \isavar{sPair}\ \isavar{sUni}\ \isavar{sPow}\ \isavar{sSep}\ \isavar{sRep}\ \isavar{sOmg}\ \isavar{F}\ \isavar{z}\ \isavar{G}{\isacharparenright}{\kern0pt}\ \isavar{n}{\isacharparenright}{\kern0pt}}%
}%
\SNIP{Hybrids-Paper-Statements:thm:gml-rec-suc+1-0}{%
\isakeywordONE{thm}\isamarkupfalse%
\ gml{\isacharunderscore}{\kern0pt}rec{\isacharunderscore}{\kern0pt}suc%
\isanewline%
}%
\SNIP{Hybrids-Paper-Statements:thm:gml-rec-suc+1-1}{%
\isa{{\isasymlbrakk}\isaconst{gml{\isacharunderscore}{\kern0pt}nat}\ \isavar{sS}\ \isavar{sEq}\ \isavar{sMem}\ \isavar{sAll}\ \isavar{W}\ \isavar{HS}\ \isavar{ent}\ \isavar{sEmp}\ \isavar{sPair}\ \isavar{sUni}\ \isavar{sPow}\ \isavar{sSep}\ \isavar{sRep}\ \isavar{sOmg}{\isacharsemicolon}{\kern0pt}\ \isaconst{wfcW}\ \isavar{W}\ \isavar{{\isasymDelta}}{\isacharsemicolon}{\kern0pt}\ \isavar{ent}\ \isavar{{\isasymDelta}}\ {\isacharparenleft}{\kern0pt}\isavar{sS}\ \isavar{F}{\isacharparenright}{\kern0pt}{\isacharsemicolon}{\kern0pt}\ \isavar{ent}\ \isavar{{\isasymDelta}}\ {\isacharparenleft}{\kern0pt}\isavar{sS}\ \isavar{z}{\isacharparenright}{\kern0pt}{\isacharsemicolon}{\kern0pt}\ \isavar{ent}\ \isavar{{\isasymDelta}}\ {\isacharparenleft}{\kern0pt}\isavar{sS}\ \isavar{G}{\isacharparenright}{\kern0pt}{\isacharsemicolon}{\kern0pt}\ \isavar{ent}\ \isavar{{\isasymDelta}}\ {\isacharparenleft}{\kern0pt}\isavar{sMem}\ \isavar{z}\ {\isacharparenleft}{\kern0pt}\isaconst{gml{\isacharunderscore}{\kern0pt}pib{\isachardot}{\kern0pt}gml{\isacharunderscore}{\kern0pt}app}\ \isavar{sMem}\ \isavar{sPair}\ \isavar{sUni}\ \isavar{sSep}\ \isavar{F}\ \isavar{sEmp}{\isacharparenright}{\kern0pt}{\isacharparenright}{\kern0pt}{\isacharsemicolon}{\kern0pt}\ {\isasymAnd}\isabound{{\isasymDelta}{\isacharprime}{\kern0pt}}\ \isabound{m}\ \isabound{y}{\isachardot}{\kern0pt}\ {\isasymlbrakk}\isaconst{wfcW}\ \isavar{W}\ \isabound{{\isasymDelta}{\isacharprime}{\kern0pt}}{\isacharsemicolon}{\kern0pt}\ {\isasymAnd}\isabound{{\isasymphi}}{\isachardot}{\kern0pt}\ \isavar{ent}\ \isavar{{\isasymDelta}}\ \isabound{{\isasymphi}}\ {\isasymLongrightarrow}\ \isavar{ent}\ \isabound{{\isasymDelta}{\isacharprime}{\kern0pt}}\ \isabound{{\isasymphi}}{\isacharsemicolon}{\kern0pt}\ \isavar{ent}\ \isabound{{\isasymDelta}{\isacharprime}{\kern0pt}}\ {\isacharparenleft}{\kern0pt}\isavar{sMem}\ \isabound{m}\ {\isacharparenleft}{\kern0pt}\isaconst{gml{\isacharunderscore}{\kern0pt}nat{\isachardot}{\kern0pt}gml{\isacharunderscore}{\kern0pt}N}\ \isavar{sMem}\ \isavar{sAll}\ \isavar{sEmp}\ \isavar{sPair}\ \isavar{sUni}\ \isavar{sPow}\ \isavar{sSep}\ \isavar{sOmg}{\isacharparenright}{\kern0pt}{\isacharparenright}{\kern0pt}{\isacharsemicolon}{\kern0pt}\ \isavar{ent}\ \isabound{{\isasymDelta}{\isacharprime}{\kern0pt}}\ {\isacharparenleft}{\kern0pt}\isavar{sMem}\ \isabound{y}\ {\isacharparenleft}{\kern0pt}\isaconst{gml{\isacharunderscore}{\kern0pt}pib{\isachardot}{\kern0pt}gml{\isacharunderscore}{\kern0pt}app}\ \isavar{sMem}\ \isavar{sPair}\ \isavar{sUni}\ \isavar{sSep}\ \isavar{F}\ \isabound{m}{\isacharparenright}{\kern0pt}{\isacharparenright}{\kern0pt}{\isasymrbrakk}\ {\isasymLongrightarrow}\ \isavar{ent}\ \isabound{{\isasymDelta}{\isacharprime}{\kern0pt}}\ {\isacharparenleft}{\kern0pt}\isavar{sMem}\ {\isacharparenleft}{\kern0pt}\isaconst{gml{\isacharunderscore}{\kern0pt}pib{\isachardot}{\kern0pt}gml{\isacharunderscore}{\kern0pt}app}\ \isavar{sMem}\ \isavar{sPair}\ \isavar{sUni}\ \isavar{sSep}\ {\isacharparenleft}{\kern0pt}\isaconst{gml{\isacharunderscore}{\kern0pt}pib{\isachardot}{\kern0pt}gml{\isacharunderscore}{\kern0pt}app}\ \isavar{sMem}\ \isavar{sPair}\ \isavar{sUni}\ \isavar{sSep}\ \isavar{G}\ \isabound{m}{\isacharparenright}{\kern0pt}\ \isabound{y}{\isacharparenright}{\kern0pt}\ {\isacharparenleft}{\kern0pt}\isaconst{gml{\isacharunderscore}{\kern0pt}pib{\isachardot}{\kern0pt}gml{\isacharunderscore}{\kern0pt}app}\ \isavar{sMem}\ \isavar{sPair}\ \isavar{sUni}\ \isavar{sSep}\ \isavar{F}\ {\isacharparenleft}{\kern0pt}\isaconst{gml{\isacharunderscore}{\kern0pt}pib{\isachardot}{\kern0pt}gml{\isacharunderscore}{\kern0pt}suc}\ \isavar{sPair}\ \isavar{sUni}\ \isabound{m}{\isacharparenright}{\kern0pt}{\isacharparenright}{\kern0pt}{\isacharparenright}{\kern0pt}{\isacharsemicolon}{\kern0pt}\ \isavar{ent}\ \isavar{{\isasymDelta}}\ {\isacharparenleft}{\kern0pt}\isavar{sMem}\ \isavar{n}\ {\isacharparenleft}{\kern0pt}\isaconst{gml{\isacharunderscore}{\kern0pt}nat{\isachardot}{\kern0pt}gml{\isacharunderscore}{\kern0pt}N}\ \isavar{sMem}\ \isavar{sAll}\ \isavar{sEmp}\ \isavar{sPair}\ \isavar{sUni}\ \isavar{sPow}\ \isavar{sSep}\ \isavar{sOmg}{\isacharparenright}{\kern0pt}{\isacharparenright}{\kern0pt}{\isasymrbrakk}\ {\isasymLongrightarrow}\ \isavar{ent}\ \isavar{{\isasymDelta}}\ {\isacharparenleft}{\kern0pt}\isavar{sEq}\ {\isacharparenleft}{\kern0pt}\isaconst{gml{\isacharunderscore}{\kern0pt}nat{\isachardot}{\kern0pt}gml{\isacharunderscore}{\kern0pt}rec}\ \isavar{sMem}\ \isavar{sAll}\ \isavar{sEmp}\ \isavar{sPair}\ \isavar{sUni}\ \isavar{sPow}\ \isavar{sSep}\ \isavar{sRep}\ \isavar{sOmg}\ \isavar{F}\ \isavar{z}\ \isavar{G}\ {\isacharparenleft}{\kern0pt}\isaconst{gml{\isacharunderscore}{\kern0pt}pib{\isachardot}{\kern0pt}gml{\isacharunderscore}{\kern0pt}suc}\ \isavar{sPair}\ \isavar{sUni}\ \isavar{n}{\isacharparenright}{\kern0pt}{\isacharparenright}{\kern0pt}\ {\isacharparenleft}{\kern0pt}\isaconst{gml{\isacharunderscore}{\kern0pt}pib{\isachardot}{\kern0pt}gml{\isacharunderscore}{\kern0pt}app}\ \isavar{sMem}\ \isavar{sPair}\ \isavar{sUni}\ \isavar{sSep}\ {\isacharparenleft}{\kern0pt}\isaconst{gml{\isacharunderscore}{\kern0pt}pib{\isachardot}{\kern0pt}gml{\isacharunderscore}{\kern0pt}app}\ \isavar{sMem}\ \isavar{sPair}\ \isavar{sUni}\ \isavar{sSep}\ \isavar{G}\ \isavar{n}{\isacharparenright}{\kern0pt}\ {\isacharparenleft}{\kern0pt}\isaconst{gml{\isacharunderscore}{\kern0pt}nat{\isachardot}{\kern0pt}gml{\isacharunderscore}{\kern0pt}rec}\ \isavar{sMem}\ \isavar{sAll}\ \isavar{sEmp}\ \isavar{sPair}\ \isavar{sUni}\ \isavar{sPow}\ \isavar{sSep}\ \isavar{sRep}\ \isavar{sOmg}\ \isavar{F}\ \isavar{z}\ \isavar{G}\ \isavar{n}{\isacharparenright}{\kern0pt}{\isacharparenright}{\kern0pt}{\isacharparenright}{\kern0pt}}%
}%
\SNIP{Hybrids-Paper-Statements:thm:gml-rec-zero+1-0}{%
\isakeywordONE{thm}\isamarkupfalse%
\ gml{\isacharunderscore}{\kern0pt}rec{\isacharunderscore}{\kern0pt}zero%
\isanewline%
}%
\SNIP{Hybrids-Paper-Statements:thm:gml-rec-zero+1-1}{%
\isa{{\isasymlbrakk}\isaconst{gml{\isacharunderscore}{\kern0pt}nat}\ \isavar{sS}\ \isavar{sEq}\ \isavar{sMem}\ \isavar{sAll}\ \isavar{W}\ \isavar{HS}\ \isavar{ent}\ \isavar{sEmp}\ \isavar{sPair}\ \isavar{sUni}\ \isavar{sPow}\ \isavar{sSep}\ \isavar{sRep}\ \isavar{sOmg}{\isacharsemicolon}{\kern0pt}\ \isaconst{wfcW}\ \isavar{W}\ \isavar{{\isasymDelta}}{\isacharsemicolon}{\kern0pt}\ \isavar{ent}\ \isavar{{\isasymDelta}}\ {\isacharparenleft}{\kern0pt}\isavar{sS}\ \isavar{F}{\isacharparenright}{\kern0pt}{\isacharsemicolon}{\kern0pt}\ \isavar{ent}\ \isavar{{\isasymDelta}}\ {\isacharparenleft}{\kern0pt}\isavar{sS}\ \isavar{z}{\isacharparenright}{\kern0pt}{\isacharsemicolon}{\kern0pt}\ \isavar{ent}\ \isavar{{\isasymDelta}}\ {\isacharparenleft}{\kern0pt}\isavar{sS}\ \isavar{G}{\isacharparenright}{\kern0pt}{\isacharsemicolon}{\kern0pt}\ \isavar{ent}\ \isavar{{\isasymDelta}}\ {\isacharparenleft}{\kern0pt}\isavar{sMem}\ \isavar{z}\ {\isacharparenleft}{\kern0pt}\isaconst{gml{\isacharunderscore}{\kern0pt}pib{\isachardot}{\kern0pt}gml{\isacharunderscore}{\kern0pt}app}\ \isavar{sMem}\ \isavar{sPair}\ \isavar{sUni}\ \isavar{sSep}\ \isavar{F}\ \isavar{sEmp}{\isacharparenright}{\kern0pt}{\isacharparenright}{\kern0pt}{\isacharsemicolon}{\kern0pt}\ {\isasymAnd}\isabound{{\isasymDelta}{\isacharprime}{\kern0pt}}\ \isabound{m}\ \isabound{y}{\isachardot}{\kern0pt}\ {\isasymlbrakk}\isaconst{wfcW}\ \isavar{W}\ \isabound{{\isasymDelta}{\isacharprime}{\kern0pt}}{\isacharsemicolon}{\kern0pt}\ {\isasymAnd}\isabound{{\isasymphi}}{\isachardot}{\kern0pt}\ \isavar{ent}\ \isavar{{\isasymDelta}}\ \isabound{{\isasymphi}}\ {\isasymLongrightarrow}\ \isavar{ent}\ \isabound{{\isasymDelta}{\isacharprime}{\kern0pt}}\ \isabound{{\isasymphi}}{\isacharsemicolon}{\kern0pt}\ \isavar{ent}\ \isabound{{\isasymDelta}{\isacharprime}{\kern0pt}}\ {\isacharparenleft}{\kern0pt}\isavar{sMem}\ \isabound{m}\ {\isacharparenleft}{\kern0pt}\isaconst{gml{\isacharunderscore}{\kern0pt}nat{\isachardot}{\kern0pt}gml{\isacharunderscore}{\kern0pt}N}\ \isavar{sMem}\ \isavar{sAll}\ \isavar{sEmp}\ \isavar{sPair}\ \isavar{sUni}\ \isavar{sPow}\ \isavar{sSep}\ \isavar{sOmg}{\isacharparenright}{\kern0pt}{\isacharparenright}{\kern0pt}{\isacharsemicolon}{\kern0pt}\ \isavar{ent}\ \isabound{{\isasymDelta}{\isacharprime}{\kern0pt}}\ {\isacharparenleft}{\kern0pt}\isavar{sMem}\ \isabound{y}\ {\isacharparenleft}{\kern0pt}\isaconst{gml{\isacharunderscore}{\kern0pt}pib{\isachardot}{\kern0pt}gml{\isacharunderscore}{\kern0pt}app}\ \isavar{sMem}\ \isavar{sPair}\ \isavar{sUni}\ \isavar{sSep}\ \isavar{F}\ \isabound{m}{\isacharparenright}{\kern0pt}{\isacharparenright}{\kern0pt}{\isasymrbrakk}\ {\isasymLongrightarrow}\ \isavar{ent}\ \isabound{{\isasymDelta}{\isacharprime}{\kern0pt}}\ {\isacharparenleft}{\kern0pt}\isavar{sMem}\ {\isacharparenleft}{\kern0pt}\isaconst{gml{\isacharunderscore}{\kern0pt}pib{\isachardot}{\kern0pt}gml{\isacharunderscore}{\kern0pt}app}\ \isavar{sMem}\ \isavar{sPair}\ \isavar{sUni}\ \isavar{sSep}\ {\isacharparenleft}{\kern0pt}\isaconst{gml{\isacharunderscore}{\kern0pt}pib{\isachardot}{\kern0pt}gml{\isacharunderscore}{\kern0pt}app}\ \isavar{sMem}\ \isavar{sPair}\ \isavar{sUni}\ \isavar{sSep}\ \isavar{G}\ \isabound{m}{\isacharparenright}{\kern0pt}\ \isabound{y}{\isacharparenright}{\kern0pt}\ {\isacharparenleft}{\kern0pt}\isaconst{gml{\isacharunderscore}{\kern0pt}pib{\isachardot}{\kern0pt}gml{\isacharunderscore}{\kern0pt}app}\ \isavar{sMem}\ \isavar{sPair}\ \isavar{sUni}\ \isavar{sSep}\ \isavar{F}\ {\isacharparenleft}{\kern0pt}\isaconst{gml{\isacharunderscore}{\kern0pt}pib{\isachardot}{\kern0pt}gml{\isacharunderscore}{\kern0pt}suc}\ \isavar{sPair}\ \isavar{sUni}\ \isabound{m}{\isacharparenright}{\kern0pt}{\isacharparenright}{\kern0pt}{\isacharparenright}{\kern0pt}{\isasymrbrakk}\ {\isasymLongrightarrow}\ \isavar{ent}\ \isavar{{\isasymDelta}}\ {\isacharparenleft}{\kern0pt}\isavar{sEq}\ {\isacharparenleft}{\kern0pt}\isaconst{gml{\isacharunderscore}{\kern0pt}nat{\isachardot}{\kern0pt}gml{\isacharunderscore}{\kern0pt}rec}\ \isavar{sMem}\ \isavar{sAll}\ \isavar{sEmp}\ \isavar{sPair}\ \isavar{sUni}\ \isavar{sPow}\ \isavar{sSep}\ \isavar{sRep}\ \isavar{sOmg}\ \isavar{F}\ \isavar{z}\ \isavar{G}\ \isavar{sEmp}{\isacharparenright}{\kern0pt}\ \isavar{z}{\isacharparenright}{\kern0pt}}%
}%
\SNIP{Hybrids-Paper-Statements:thm:gml-ttrec-mem+1-0}{%
\isakeywordONE{thm}\isamarkupfalse%
\ gml{\isacharunderscore}{\kern0pt}ttrec{\isacharunderscore}{\kern0pt}mem%
\isanewline%
}%
\SNIP{Hybrids-Paper-Statements:thm:gml-ttrec-mem+1-1}{%
\isa{{\isasymlbrakk}\isaconst{gml{\isacharunderscore}{\kern0pt}nat}\ \isavar{sS}\ \isavar{sEq}\ \isavar{sMem}\ \isavar{sAll}\ \isavar{W}\ \isavar{HS}\ \isavar{ent}\ \isavar{sEmp}\ \isavar{sPair}\ \isavar{sUni}\ \isavar{sPow}\ \isavar{sSep}\ \isavar{sRep}\ \isavar{sOmg}{\isacharsemicolon}{\kern0pt}\ \isaconst{wfcW}\ \isavar{W}\ \isavar{{\isasymDelta}}{\isacharsemicolon}{\kern0pt}\ \isavar{W}\ \isavar{C}{\isacharsemicolon}{\kern0pt}\ \isavar{W}\ \isavar{s}{\isacharsemicolon}{\kern0pt}\ \isavar{ent}\ \isavar{{\isasymDelta}}\ {\isacharparenleft}{\kern0pt}\isavar{sS}\ \isavar{z}{\isacharparenright}{\kern0pt}{\isacharsemicolon}{\kern0pt}\ {\isasymAnd}\isabound{{\isasymDelta}{\isacharprime}{\kern0pt}}\ \isabound{x}{\isachardot}{\kern0pt}\ {\isasymlbrakk}\isaconst{wfcW}\ \isavar{W}\ \isabound{{\isasymDelta}{\isacharprime}{\kern0pt}}{\isacharsemicolon}{\kern0pt}\ {\isasymAnd}\isabound{{\isasymphi}}{\isachardot}{\kern0pt}\ \isavar{ent}\ \isavar{{\isasymDelta}}\ \isabound{{\isasymphi}}\ {\isasymLongrightarrow}\ \isavar{ent}\ \isabound{{\isasymDelta}{\isacharprime}{\kern0pt}}\ \isabound{{\isasymphi}}{\isacharsemicolon}{\kern0pt}\ \isavar{ent}\ \isabound{{\isasymDelta}{\isacharprime}{\kern0pt}}\ {\isacharparenleft}{\kern0pt}\isavar{sS}\ \isabound{x}{\isacharparenright}{\kern0pt}{\isacharsemicolon}{\kern0pt}\ \isavar{ent}\ \isabound{{\isasymDelta}{\isacharprime}{\kern0pt}}\ {\isacharparenleft}{\kern0pt}\isavar{sMem}\ \isabound{x}\ {\isacharparenleft}{\kern0pt}\isaconst{gml{\isacharunderscore}{\kern0pt}nat{\isachardot}{\kern0pt}gml{\isacharunderscore}{\kern0pt}N}\ \isavar{sMem}\ \isavar{sAll}\ \isavar{sEmp}\ \isavar{sPair}\ \isavar{sUni}\ \isavar{sPow}\ \isavar{sSep}\ \isavar{sOmg}{\isacharparenright}{\kern0pt}{\isacharparenright}{\kern0pt}{\isasymrbrakk}\ {\isasymLongrightarrow}\ \isavar{ent}\ \isabound{{\isasymDelta}{\isacharprime}{\kern0pt}}\ {\isacharparenleft}{\kern0pt}\isavar{sS}\ {\isacharparenleft}{\kern0pt}\isaconst{bsub}\ \isabound{x}\ \isavar{C}{\isacharparenright}{\kern0pt}{\isacharparenright}{\kern0pt}{\isacharsemicolon}{\kern0pt}\ \isavar{ent}\ \isavar{{\isasymDelta}}\ {\isacharparenleft}{\kern0pt}\isavar{sMem}\ \isavar{z}\ {\isacharparenleft}{\kern0pt}\isaconst{bsub}\ \isavar{sEmp}\ \isavar{C}{\isacharparenright}{\kern0pt}{\isacharparenright}{\kern0pt}{\isacharsemicolon}{\kern0pt}\ {\isasymAnd}\isabound{{\isasymDelta}{\isacharprime}{\kern0pt}}\ \isabound{m}\ \isabound{y}{\isachardot}{\kern0pt}\ {\isasymlbrakk}\isaconst{wfcW}\ \isavar{W}\ \isabound{{\isasymDelta}{\isacharprime}{\kern0pt}}{\isacharsemicolon}{\kern0pt}\ {\isasymAnd}\isabound{{\isasymphi}}{\isachardot}{\kern0pt}\ \isavar{ent}\ \isavar{{\isasymDelta}}\ \isabound{{\isasymphi}}\ {\isasymLongrightarrow}\ \isavar{ent}\ \isabound{{\isasymDelta}{\isacharprime}{\kern0pt}}\ \isabound{{\isasymphi}}{\isacharsemicolon}{\kern0pt}\ \isavar{ent}\ \isabound{{\isasymDelta}{\isacharprime}{\kern0pt}}\ {\isacharparenleft}{\kern0pt}\isavar{sMem}\ \isabound{m}\ {\isacharparenleft}{\kern0pt}\isaconst{gml{\isacharunderscore}{\kern0pt}nat{\isachardot}{\kern0pt}gml{\isacharunderscore}{\kern0pt}N}\ \isavar{sMem}\ \isavar{sAll}\ \isavar{sEmp}\ \isavar{sPair}\ \isavar{sUni}\ \isavar{sPow}\ \isavar{sSep}\ \isavar{sOmg}{\isacharparenright}{\kern0pt}{\isacharparenright}{\kern0pt}{\isacharsemicolon}{\kern0pt}\ \isavar{ent}\ \isabound{{\isasymDelta}{\isacharprime}{\kern0pt}}\ {\isacharparenleft}{\kern0pt}\isavar{sS}\ \isabound{y}{\isacharparenright}{\kern0pt}{\isacharsemicolon}{\kern0pt}\ \isavar{ent}\ \isabound{{\isasymDelta}{\isacharprime}{\kern0pt}}\ {\isacharparenleft}{\kern0pt}\isavar{sMem}\ \isabound{y}\ {\isacharparenleft}{\kern0pt}\isaconst{bsub}\ \isabound{m}\ \isavar{C}{\isacharparenright}{\kern0pt}{\isacharparenright}{\kern0pt}{\isasymrbrakk}\ {\isasymLongrightarrow}\ \isavar{ent}\ \isabound{{\isasymDelta}{\isacharprime}{\kern0pt}}\ {\isacharparenleft}{\kern0pt}\isavar{sMem}\ {\isacharparenleft}{\kern0pt}\isaconst{gml{\isacharunderscore}{\kern0pt}s{\isadigit{2}}}\ \isavar{s}\ \isabound{m}\ \isabound{y}{\isacharparenright}{\kern0pt}\ {\isacharparenleft}{\kern0pt}\isaconst{bsub}\ {\isacharparenleft}{\kern0pt}\isaconst{gml{\isacharunderscore}{\kern0pt}pib{\isachardot}{\kern0pt}gml{\isacharunderscore}{\kern0pt}suc}\ \isavar{sPair}\ \isavar{sUni}\ \isabound{m}{\isacharparenright}{\kern0pt}\ \isavar{C}{\isacharparenright}{\kern0pt}{\isacharparenright}{\kern0pt}{\isacharsemicolon}{\kern0pt}\ \isavar{ent}\ \isavar{{\isasymDelta}}\ {\isacharparenleft}{\kern0pt}\isavar{sMem}\ \isavar{n}\ {\isacharparenleft}{\kern0pt}\isaconst{gml{\isacharunderscore}{\kern0pt}nat{\isachardot}{\kern0pt}gml{\isacharunderscore}{\kern0pt}N}\ \isavar{sMem}\ \isavar{sAll}\ \isavar{sEmp}\ \isavar{sPair}\ \isavar{sUni}\ \isavar{sPow}\ \isavar{sSep}\ \isavar{sOmg}{\isacharparenright}{\kern0pt}{\isacharparenright}{\kern0pt}{\isasymrbrakk}\ {\isasymLongrightarrow}\ \isavar{ent}\ \isavar{{\isasymDelta}}\ {\isacharparenleft}{\kern0pt}\isavar{sMem}\ {\isacharparenleft}{\kern0pt}\isaconst{gml{\isacharunderscore}{\kern0pt}nat{\isachardot}{\kern0pt}gml{\isacharunderscore}{\kern0pt}ttrec}\ \isavar{sMem}\ \isavar{sAll}\ \isavar{sEmp}\ \isavar{sPair}\ \isavar{sUni}\ \isavar{sPow}\ \isavar{sSep}\ \isavar{sRep}\ \isavar{sOmg}\ \isavar{C}\ \isavar{z}\ \isavar{s}\ \isavar{n}{\isacharparenright}{\kern0pt}\ {\isacharparenleft}{\kern0pt}\isaconst{bsub}\ \isavar{n}\ \isavar{C}{\isacharparenright}{\kern0pt}{\isacharparenright}{\kern0pt}}%
}%
\SNIP{Hybrids-Paper-Statements:thm:gml-ttrec-suc+1-0}{%
\isakeywordONE{thm}\isamarkupfalse%
\ gml{\isacharunderscore}{\kern0pt}ttrec{\isacharunderscore}{\kern0pt}suc%
\isanewline%
}%
\SNIP{Hybrids-Paper-Statements:thm:gml-ttrec-suc+1-1}{%
\isa{{\isasymlbrakk}\isaconst{gml{\isacharunderscore}{\kern0pt}nat}\ \isavar{sS}\ \isavar{sEq}\ \isavar{sMem}\ \isavar{sAll}\ \isavar{W}\ \isavar{HS}\ \isavar{ent}\ \isavar{sEmp}\ \isavar{sPair}\ \isavar{sUni}\ \isavar{sPow}\ \isavar{sSep}\ \isavar{sRep}\ \isavar{sOmg}{\isacharsemicolon}{\kern0pt}\ \isaconst{wfcW}\ \isavar{W}\ \isavar{{\isasymDelta}}{\isacharsemicolon}{\kern0pt}\ \isavar{W}\ \isavar{C}{\isacharsemicolon}{\kern0pt}\ \isavar{W}\ \isavar{s}{\isacharsemicolon}{\kern0pt}\ \isavar{ent}\ \isavar{{\isasymDelta}}\ {\isacharparenleft}{\kern0pt}\isavar{sS}\ \isavar{z}{\isacharparenright}{\kern0pt}{\isacharsemicolon}{\kern0pt}\ {\isasymAnd}\isabound{{\isasymDelta}{\isacharprime}{\kern0pt}}\ \isabound{x}{\isachardot}{\kern0pt}\ {\isasymlbrakk}\isaconst{wfcW}\ \isavar{W}\ \isabound{{\isasymDelta}{\isacharprime}{\kern0pt}}{\isacharsemicolon}{\kern0pt}\ {\isasymAnd}\isabound{{\isasymphi}}{\isachardot}{\kern0pt}\ \isavar{ent}\ \isavar{{\isasymDelta}}\ \isabound{{\isasymphi}}\ {\isasymLongrightarrow}\ \isavar{ent}\ \isabound{{\isasymDelta}{\isacharprime}{\kern0pt}}\ \isabound{{\isasymphi}}{\isacharsemicolon}{\kern0pt}\ \isavar{ent}\ \isabound{{\isasymDelta}{\isacharprime}{\kern0pt}}\ {\isacharparenleft}{\kern0pt}\isavar{sS}\ \isabound{x}{\isacharparenright}{\kern0pt}{\isacharsemicolon}{\kern0pt}\ \isavar{ent}\ \isabound{{\isasymDelta}{\isacharprime}{\kern0pt}}\ {\isacharparenleft}{\kern0pt}\isavar{sMem}\ \isabound{x}\ {\isacharparenleft}{\kern0pt}\isaconst{gml{\isacharunderscore}{\kern0pt}nat{\isachardot}{\kern0pt}gml{\isacharunderscore}{\kern0pt}N}\ \isavar{sMem}\ \isavar{sAll}\ \isavar{sEmp}\ \isavar{sPair}\ \isavar{sUni}\ \isavar{sPow}\ \isavar{sSep}\ \isavar{sOmg}{\isacharparenright}{\kern0pt}{\isacharparenright}{\kern0pt}{\isasymrbrakk}\ {\isasymLongrightarrow}\ \isavar{ent}\ \isabound{{\isasymDelta}{\isacharprime}{\kern0pt}}\ {\isacharparenleft}{\kern0pt}\isavar{sS}\ {\isacharparenleft}{\kern0pt}\isaconst{bsub}\ \isabound{x}\ \isavar{C}{\isacharparenright}{\kern0pt}{\isacharparenright}{\kern0pt}{\isacharsemicolon}{\kern0pt}\ \isavar{ent}\ \isavar{{\isasymDelta}}\ {\isacharparenleft}{\kern0pt}\isavar{sMem}\ \isavar{z}\ {\isacharparenleft}{\kern0pt}\isaconst{bsub}\ \isavar{sEmp}\ \isavar{C}{\isacharparenright}{\kern0pt}{\isacharparenright}{\kern0pt}{\isacharsemicolon}{\kern0pt}\ {\isasymAnd}\isabound{{\isasymDelta}{\isacharprime}{\kern0pt}}\ \isabound{m}\ \isabound{y}{\isachardot}{\kern0pt}\ {\isasymlbrakk}\isaconst{wfcW}\ \isavar{W}\ \isabound{{\isasymDelta}{\isacharprime}{\kern0pt}}{\isacharsemicolon}{\kern0pt}\ {\isasymAnd}\isabound{{\isasymphi}}{\isachardot}{\kern0pt}\ \isavar{ent}\ \isavar{{\isasymDelta}}\ \isabound{{\isasymphi}}\ {\isasymLongrightarrow}\ \isavar{ent}\ \isabound{{\isasymDelta}{\isacharprime}{\kern0pt}}\ \isabound{{\isasymphi}}{\isacharsemicolon}{\kern0pt}\ \isavar{ent}\ \isabound{{\isasymDelta}{\isacharprime}{\kern0pt}}\ {\isacharparenleft}{\kern0pt}\isavar{sMem}\ \isabound{m}\ {\isacharparenleft}{\kern0pt}\isaconst{gml{\isacharunderscore}{\kern0pt}nat{\isachardot}{\kern0pt}gml{\isacharunderscore}{\kern0pt}N}\ \isavar{sMem}\ \isavar{sAll}\ \isavar{sEmp}\ \isavar{sPair}\ \isavar{sUni}\ \isavar{sPow}\ \isavar{sSep}\ \isavar{sOmg}{\isacharparenright}{\kern0pt}{\isacharparenright}{\kern0pt}{\isacharsemicolon}{\kern0pt}\ \isavar{ent}\ \isabound{{\isasymDelta}{\isacharprime}{\kern0pt}}\ {\isacharparenleft}{\kern0pt}\isavar{sS}\ \isabound{y}{\isacharparenright}{\kern0pt}{\isacharsemicolon}{\kern0pt}\ \isavar{ent}\ \isabound{{\isasymDelta}{\isacharprime}{\kern0pt}}\ {\isacharparenleft}{\kern0pt}\isavar{sMem}\ \isabound{y}\ {\isacharparenleft}{\kern0pt}\isaconst{bsub}\ \isabound{m}\ \isavar{C}{\isacharparenright}{\kern0pt}{\isacharparenright}{\kern0pt}{\isasymrbrakk}\ {\isasymLongrightarrow}\ \isavar{ent}\ \isabound{{\isasymDelta}{\isacharprime}{\kern0pt}}\ {\isacharparenleft}{\kern0pt}\isavar{sMem}\ {\isacharparenleft}{\kern0pt}\isaconst{gml{\isacharunderscore}{\kern0pt}s{\isadigit{2}}}\ \isavar{s}\ \isabound{m}\ \isabound{y}{\isacharparenright}{\kern0pt}\ {\isacharparenleft}{\kern0pt}\isaconst{bsub}\ {\isacharparenleft}{\kern0pt}\isaconst{gml{\isacharunderscore}{\kern0pt}pib{\isachardot}{\kern0pt}gml{\isacharunderscore}{\kern0pt}suc}\ \isavar{sPair}\ \isavar{sUni}\ \isabound{m}{\isacharparenright}{\kern0pt}\ \isavar{C}{\isacharparenright}{\kern0pt}{\isacharparenright}{\kern0pt}{\isacharsemicolon}{\kern0pt}\ \isavar{ent}\ \isavar{{\isasymDelta}}\ {\isacharparenleft}{\kern0pt}\isavar{sMem}\ \isavar{n}\ {\isacharparenleft}{\kern0pt}\isaconst{gml{\isacharunderscore}{\kern0pt}nat{\isachardot}{\kern0pt}gml{\isacharunderscore}{\kern0pt}N}\ \isavar{sMem}\ \isavar{sAll}\ \isavar{sEmp}\ \isavar{sPair}\ \isavar{sUni}\ \isavar{sPow}\ \isavar{sSep}\ \isavar{sOmg}{\isacharparenright}{\kern0pt}{\isacharparenright}{\kern0pt}{\isasymrbrakk}\ {\isasymLongrightarrow}\ \isavar{ent}\ \isavar{{\isasymDelta}}\ {\isacharparenleft}{\kern0pt}\isavar{sEq}\ {\isacharparenleft}{\kern0pt}\isaconst{gml{\isacharunderscore}{\kern0pt}nat{\isachardot}{\kern0pt}gml{\isacharunderscore}{\kern0pt}ttrec}\ \isavar{sMem}\ \isavar{sAll}\ \isavar{sEmp}\ \isavar{sPair}\ \isavar{sUni}\ \isavar{sPow}\ \isavar{sSep}\ \isavar{sRep}\ \isavar{sOmg}\ \isavar{C}\ \isavar{z}\ \isavar{s}\ {\isacharparenleft}{\kern0pt}\isaconst{gml{\isacharunderscore}{\kern0pt}pib{\isachardot}{\kern0pt}gml{\isacharunderscore}{\kern0pt}suc}\ \isavar{sPair}\ \isavar{sUni}\ \isavar{n}{\isacharparenright}{\kern0pt}{\isacharparenright}{\kern0pt}\ {\isacharparenleft}{\kern0pt}\isaconst{gml{\isacharunderscore}{\kern0pt}s{\isadigit{2}}}\ \isavar{s}\ \isavar{n}\ {\isacharparenleft}{\kern0pt}\isaconst{gml{\isacharunderscore}{\kern0pt}nat{\isachardot}{\kern0pt}gml{\isacharunderscore}{\kern0pt}ttrec}\ \isavar{sMem}\ \isavar{sAll}\ \isavar{sEmp}\ \isavar{sPair}\ \isavar{sUni}\ \isavar{sPow}\ \isavar{sSep}\ \isavar{sRep}\ \isavar{sOmg}\ \isavar{C}\ \isavar{z}\ \isavar{s}\ \isavar{n}{\isacharparenright}{\kern0pt}{\isacharparenright}{\kern0pt}{\isacharparenright}{\kern0pt}}%
}%
\SNIP{Hybrids-Paper-Statements:thm:gml-ttrec-zero+1-0}{%
\isakeywordONE{thm}\isamarkupfalse%
\ gml{\isacharunderscore}{\kern0pt}ttrec{\isacharunderscore}{\kern0pt}zero%
\isanewline%
}%
\SNIP{Hybrids-Paper-Statements:thm:gml-ttrec-zero+1-1}{%
\isa{{\isasymlbrakk}\isaconst{gml{\isacharunderscore}{\kern0pt}nat}\ \isavar{sS}\ \isavar{sEq}\ \isavar{sMem}\ \isavar{sAll}\ \isavar{W}\ \isavar{HS}\ \isavar{ent}\ \isavar{sEmp}\ \isavar{sPair}\ \isavar{sUni}\ \isavar{sPow}\ \isavar{sSep}\ \isavar{sRep}\ \isavar{sOmg}{\isacharsemicolon}{\kern0pt}\ \isaconst{wfcW}\ \isavar{W}\ \isavar{{\isasymDelta}}{\isacharsemicolon}{\kern0pt}\ \isavar{W}\ \isavar{C}{\isacharsemicolon}{\kern0pt}\ \isavar{W}\ \isavar{s}{\isacharsemicolon}{\kern0pt}\ \isavar{ent}\ \isavar{{\isasymDelta}}\ {\isacharparenleft}{\kern0pt}\isavar{sS}\ \isavar{z}{\isacharparenright}{\kern0pt}{\isacharsemicolon}{\kern0pt}\ {\isasymAnd}\isabound{{\isasymDelta}{\isacharprime}{\kern0pt}}\ \isabound{x}{\isachardot}{\kern0pt}\ {\isasymlbrakk}\isaconst{wfcW}\ \isavar{W}\ \isabound{{\isasymDelta}{\isacharprime}{\kern0pt}}{\isacharsemicolon}{\kern0pt}\ {\isasymAnd}\isabound{{\isasymphi}}{\isachardot}{\kern0pt}\ \isavar{ent}\ \isavar{{\isasymDelta}}\ \isabound{{\isasymphi}}\ {\isasymLongrightarrow}\ \isavar{ent}\ \isabound{{\isasymDelta}{\isacharprime}{\kern0pt}}\ \isabound{{\isasymphi}}{\isacharsemicolon}{\kern0pt}\ \isavar{ent}\ \isabound{{\isasymDelta}{\isacharprime}{\kern0pt}}\ {\isacharparenleft}{\kern0pt}\isavar{sS}\ \isabound{x}{\isacharparenright}{\kern0pt}{\isacharsemicolon}{\kern0pt}\ \isavar{ent}\ \isabound{{\isasymDelta}{\isacharprime}{\kern0pt}}\ {\isacharparenleft}{\kern0pt}\isavar{sMem}\ \isabound{x}\ {\isacharparenleft}{\kern0pt}\isaconst{gml{\isacharunderscore}{\kern0pt}nat{\isachardot}{\kern0pt}gml{\isacharunderscore}{\kern0pt}N}\ \isavar{sMem}\ \isavar{sAll}\ \isavar{sEmp}\ \isavar{sPair}\ \isavar{sUni}\ \isavar{sPow}\ \isavar{sSep}\ \isavar{sOmg}{\isacharparenright}{\kern0pt}{\isacharparenright}{\kern0pt}{\isasymrbrakk}\ {\isasymLongrightarrow}\ \isavar{ent}\ \isabound{{\isasymDelta}{\isacharprime}{\kern0pt}}\ {\isacharparenleft}{\kern0pt}\isavar{sS}\ {\isacharparenleft}{\kern0pt}\isaconst{bsub}\ \isabound{x}\ \isavar{C}{\isacharparenright}{\kern0pt}{\isacharparenright}{\kern0pt}{\isacharsemicolon}{\kern0pt}\ \isavar{ent}\ \isavar{{\isasymDelta}}\ {\isacharparenleft}{\kern0pt}\isavar{sMem}\ \isavar{z}\ {\isacharparenleft}{\kern0pt}\isaconst{bsub}\ \isavar{sEmp}\ \isavar{C}{\isacharparenright}{\kern0pt}{\isacharparenright}{\kern0pt}{\isacharsemicolon}{\kern0pt}\ {\isasymAnd}\isabound{{\isasymDelta}{\isacharprime}{\kern0pt}}\ \isabound{m}\ \isabound{y}{\isachardot}{\kern0pt}\ {\isasymlbrakk}\isaconst{wfcW}\ \isavar{W}\ \isabound{{\isasymDelta}{\isacharprime}{\kern0pt}}{\isacharsemicolon}{\kern0pt}\ {\isasymAnd}\isabound{{\isasymphi}}{\isachardot}{\kern0pt}\ \isavar{ent}\ \isavar{{\isasymDelta}}\ \isabound{{\isasymphi}}\ {\isasymLongrightarrow}\ \isavar{ent}\ \isabound{{\isasymDelta}{\isacharprime}{\kern0pt}}\ \isabound{{\isasymphi}}{\isacharsemicolon}{\kern0pt}\ \isavar{ent}\ \isabound{{\isasymDelta}{\isacharprime}{\kern0pt}}\ {\isacharparenleft}{\kern0pt}\isavar{sMem}\ \isabound{m}\ {\isacharparenleft}{\kern0pt}\isaconst{gml{\isacharunderscore}{\kern0pt}nat{\isachardot}{\kern0pt}gml{\isacharunderscore}{\kern0pt}N}\ \isavar{sMem}\ \isavar{sAll}\ \isavar{sEmp}\ \isavar{sPair}\ \isavar{sUni}\ \isavar{sPow}\ \isavar{sSep}\ \isavar{sOmg}{\isacharparenright}{\kern0pt}{\isacharparenright}{\kern0pt}{\isacharsemicolon}{\kern0pt}\ \isavar{ent}\ \isabound{{\isasymDelta}{\isacharprime}{\kern0pt}}\ {\isacharparenleft}{\kern0pt}\isavar{sS}\ \isabound{y}{\isacharparenright}{\kern0pt}{\isacharsemicolon}{\kern0pt}\ \isavar{ent}\ \isabound{{\isasymDelta}{\isacharprime}{\kern0pt}}\ {\isacharparenleft}{\kern0pt}\isavar{sMem}\ \isabound{y}\ {\isacharparenleft}{\kern0pt}\isaconst{bsub}\ \isabound{m}\ \isavar{C}{\isacharparenright}{\kern0pt}{\isacharparenright}{\kern0pt}{\isasymrbrakk}\ {\isasymLongrightarrow}\ \isavar{ent}\ \isabound{{\isasymDelta}{\isacharprime}{\kern0pt}}\ {\isacharparenleft}{\kern0pt}\isavar{sMem}\ {\isacharparenleft}{\kern0pt}\isaconst{gml{\isacharunderscore}{\kern0pt}s{\isadigit{2}}}\ \isavar{s}\ \isabound{m}\ \isabound{y}{\isacharparenright}{\kern0pt}\ {\isacharparenleft}{\kern0pt}\isaconst{bsub}\ {\isacharparenleft}{\kern0pt}\isaconst{gml{\isacharunderscore}{\kern0pt}pib{\isachardot}{\kern0pt}gml{\isacharunderscore}{\kern0pt}suc}\ \isavar{sPair}\ \isavar{sUni}\ \isabound{m}{\isacharparenright}{\kern0pt}\ \isavar{C}{\isacharparenright}{\kern0pt}{\isacharparenright}{\kern0pt}{\isasymrbrakk}\ {\isasymLongrightarrow}\ \isavar{ent}\ \isavar{{\isasymDelta}}\ {\isacharparenleft}{\kern0pt}\isavar{sEq}\ {\isacharparenleft}{\kern0pt}\isaconst{gml{\isacharunderscore}{\kern0pt}nat{\isachardot}{\kern0pt}gml{\isacharunderscore}{\kern0pt}ttrec}\ \isavar{sMem}\ \isavar{sAll}\ \isavar{sEmp}\ \isavar{sPair}\ \isavar{sUni}\ \isavar{sPow}\ \isavar{sSep}\ \isavar{sRep}\ \isavar{sOmg}\ \isavar{C}\ \isavar{z}\ \isavar{s}\ \isavar{sEmp}{\isacharparenright}{\kern0pt}\ \isavar{z}{\isacharparenright}{\kern0pt}}%
}%
\SNIP{Hybrids-Paper-Statements:thm:gml-uB0-W+1-0}{%
\isakeywordONE{thm}\isamarkupfalse%
\ gml{\isacharunderscore}{\kern0pt}uB{\isadigit{0}}{\isacharunderscore}{\kern0pt}W%
\isanewline%
}%
\SNIP{Hybrids-Paper-Statements:thm:gml-uB0-W+1-1}{%
\isa{\isaconst{gml{\isacharunderscore}{\kern0pt}nat}\ \isavar{sS}\ \isavar{sEq}\ \isavar{sMem}\ \isavar{sAll}\ \isavar{W}\ \isavar{HS}\ \isavar{ent}\ \isavar{sEmp}\ \isavar{sPair}\ \isavar{sUni}\ \isavar{sPow}\ \isavar{sSep}\ \isavar{sRep}\ \isavar{sOmg}\ {\isasymLongrightarrow}\ \isaconst{wfcW}\ \isavar{W}\ {\isacharparenleft}{\kern0pt}\isaconst{gml{\isacharunderscore}{\kern0pt}nat{\isachardot}{\kern0pt}gml{\isacharunderscore}{\kern0pt}uB{\isadigit{0}}}\ \isavar{sS}\ \isavar{sEq}\ \isavar{sMem}\ \isavar{sAll}{\isacharparenright}{\kern0pt}}%
}%
\SNIP{Hybrids-Paper-Statements:thm:gml-ui-nat+1-0}{%
\isakeywordONE{thm}\isamarkupfalse%
\ gml{\isacharunderscore}{\kern0pt}ui{\isacharunderscore}{\kern0pt}nat%
\isanewline%
}%
\SNIP{Hybrids-Paper-Statements:thm:gml-ui-nat+1-1}{%
\isa{{\isasymlbrakk}\isaconst{gml{\isacharunderscore}{\kern0pt}nat}\ \isavar{sS}\ \isavar{sEq}\ \isavar{sMem}\ \isavar{sAll}\ \isavar{W}\ \isavar{HS}\ \isavar{ent}\ \isavar{sEmp}\ \isavar{sPair}\ \isavar{sUni}\ \isavar{sPow}\ \isavar{sSep}\ \isavar{sRep}\ \isavar{sOmg}{\isacharsemicolon}{\kern0pt}\ \isaconst{wfcW}\ \isavar{W}\ \isavar{{\isasymDelta}}{\isacharsemicolon}{\kern0pt}\ {\isasymAnd}\isabound{{\isasymphi}}{\isachardot}{\kern0pt}\ \isavar{ent}\ {\isacharparenleft}{\kern0pt}\isaconst{gml{\isacharunderscore}{\kern0pt}nat{\isachardot}{\kern0pt}gml{\isacharunderscore}{\kern0pt}uB{\isadigit{0}}}\ \isavar{sS}\ \isavar{sEq}\ \isavar{sMem}\ \isavar{sAll}{\isacharparenright}{\kern0pt}\ \isabound{{\isasymphi}}\ {\isasymLongrightarrow}\ \isavar{ent}\ \isavar{{\isasymDelta}}\ \isabound{{\isasymphi}}{\isasymrbrakk}\ {\isasymLongrightarrow}\ \isavar{ent}\ \isavar{{\isasymDelta}}\ {\isacharparenleft}{\kern0pt}\isavar{sMem}\ {\isacharparenleft}{\kern0pt}\isaconst{gml{\isacharunderscore}{\kern0pt}nat{\isachardot}{\kern0pt}gml{\isacharunderscore}{\kern0pt}N}\ \isavar{sMem}\ \isavar{sAll}\ \isavar{sEmp}\ \isavar{sPair}\ \isavar{sUni}\ \isavar{sPow}\ \isavar{sSep}\ \isavar{sOmg}{\isacharparenright}{\kern0pt}\ \isactrlbold v\isactrlsub {\isadigit{0}}{\isacharparenright}{\kern0pt}}%
}%
\SNIP{Hybrids-Paper-Statements:thm:gml-ui-pi+1-0}{%
\isakeywordONE{thm}\isamarkupfalse%
\ gml{\isacharunderscore}{\kern0pt}ui{\isacharunderscore}{\kern0pt}pi%
\isanewline%
}%
\SNIP{Hybrids-Paper-Statements:thm:gml-ui-pi+1-1}{%
\isa{{\isasymlbrakk}\isaconst{gml{\isacharunderscore}{\kern0pt}nat}\ \isavar{sS}\ \isavar{sEq}\ \isavar{sMem}\ \isavar{sAll}\ \isavar{W}\ \isavar{HS}\ \isavar{ent}\ \isavar{sEmp}\ \isavar{sPair}\ \isavar{sUni}\ \isavar{sPow}\ \isavar{sSep}\ \isavar{sRep}\ \isavar{sOmg}{\isacharsemicolon}{\kern0pt}\ \isaconst{wfcW}\ \isavar{W}\ \isavar{{\isasymDelta}}{\isacharsemicolon}{\kern0pt}\ {\isasymAnd}\isabound{{\isasymphi}}{\isachardot}{\kern0pt}\ \isavar{ent}\ {\isacharparenleft}{\kern0pt}\isaconst{gml{\isacharunderscore}{\kern0pt}nat{\isachardot}{\kern0pt}gml{\isacharunderscore}{\kern0pt}uB{\isadigit{0}}}\ \isavar{sS}\ \isavar{sEq}\ \isavar{sMem}\ \isavar{sAll}{\isacharparenright}{\kern0pt}\ \isabound{{\isasymphi}}\ {\isasymLongrightarrow}\ \isavar{ent}\ \isavar{{\isasymDelta}}\ \isabound{{\isasymphi}}{\isacharsemicolon}{\kern0pt}\ \isavar{ent}\ \isavar{{\isasymDelta}}\ {\isacharparenleft}{\kern0pt}\isavar{sMem}\ \isavar{a}\ \isactrlbold v\isactrlsub {\isadigit{0}}{\isacharparenright}{\kern0pt}{\isacharsemicolon}{\kern0pt}\ \isavar{W}\ \isavar{b}{\isacharsemicolon}{\kern0pt}\ {\isasymAnd}\isabound{{\isasymDelta}{\isacharprime}{\kern0pt}}\ \isabound{x}{\isachardot}{\kern0pt}\ {\isasymlbrakk}\isaconst{wfcW}\ \isavar{W}\ \isabound{{\isasymDelta}{\isacharprime}{\kern0pt}}{\isacharsemicolon}{\kern0pt}\ {\isasymAnd}\isabound{{\isasymphi}}{\isachardot}{\kern0pt}\ \isavar{ent}\ \isavar{{\isasymDelta}}\ \isabound{{\isasymphi}}\ {\isasymLongrightarrow}\ \isavar{ent}\ \isabound{{\isasymDelta}{\isacharprime}{\kern0pt}}\ \isabound{{\isasymphi}}{\isacharsemicolon}{\kern0pt}\ \isavar{ent}\ \isabound{{\isasymDelta}{\isacharprime}{\kern0pt}}\ {\isacharparenleft}{\kern0pt}\isavar{sS}\ \isabound{x}{\isacharparenright}{\kern0pt}{\isacharsemicolon}{\kern0pt}\ \isavar{ent}\ \isabound{{\isasymDelta}{\isacharprime}{\kern0pt}}\ {\isacharparenleft}{\kern0pt}\isavar{sMem}\ \isabound{x}\ \isavar{a}{\isacharparenright}{\kern0pt}{\isasymrbrakk}\ {\isasymLongrightarrow}\ \isavar{ent}\ \isabound{{\isasymDelta}{\isacharprime}{\kern0pt}}\ {\isacharparenleft}{\kern0pt}\isavar{sMem}\ {\isacharparenleft}{\kern0pt}\isaconst{bsub}\ \isabound{x}\ \isavar{b}{\isacharparenright}{\kern0pt}\ \isactrlbold v\isactrlsub {\isadigit{0}}{\isacharparenright}{\kern0pt}{\isasymrbrakk}\ {\isasymLongrightarrow}\ \isavar{ent}\ \isavar{{\isasymDelta}}\ {\isacharparenleft}{\kern0pt}\isavar{sMem}\ {\isacharparenleft}{\kern0pt}\isaconst{gml{\isacharunderscore}{\kern0pt}pib{\isachardot}{\kern0pt}gml{\isacharunderscore}{\kern0pt}pi}\ \isavar{sEq}\ \isavar{sMem}\ \isavar{sAll}\ \isavar{sPair}\ \isavar{sUni}\ \isavar{sPow}\ \isavar{sSep}\ \isavar{sRep}\ \isavar{a}\ \isavar{b}{\isacharparenright}{\kern0pt}\ \isactrlbold v\isactrlsub {\isadigit{0}}{\isacharparenright}{\kern0pt}}%
}%
\SNIP{Hybrids-Paper-Statements:thm:gml-unv-N+1-0}{%
\isakeywordONE{thm}\isamarkupfalse%
\ gml{\isacharunderscore}{\kern0pt}unv{\isacharunderscore}{\kern0pt}N%
\isanewline%
}%
\SNIP{Hybrids-Paper-Statements:thm:gml-unv-N+1-1}{%
\isa{{\isasymlbrakk}\isaconst{gml{\isacharunderscore}{\kern0pt}nat}\ \isavar{sS}\ \isavar{sEq}\ \isavar{sMem}\ \isavar{sAll}\ \isavar{W}\ \isavar{HS}\ \isavar{ent}\ \isavar{sEmp}\ \isavar{sPair}\ \isavar{sUni}\ \isavar{sPow}\ \isavar{sSep}\ \isavar{sRep}\ \isavar{sOmg}{\isacharsemicolon}{\kern0pt}\ \isaconst{wfcW}\ \isavar{W}\ \isavar{{\isasymDelta}}{\isacharsemicolon}{\kern0pt}\ \isavar{ent}\ \isavar{{\isasymDelta}}\ {\isacharparenleft}{\kern0pt}\isavar{sS}\ \isavar{u}{\isacharparenright}{\kern0pt}{\isacharsemicolon}{\kern0pt}\ \isavar{ent}\ \isavar{{\isasymDelta}}\ {\isacharparenleft}{\kern0pt}\isaconst{gset{\isacharunderscore}{\kern0pt}ops{\isachardot}{\kern0pt}gml{\isacharunderscore}{\kern0pt}Univ{\isadigit{0}}}\ \isavar{sEq}\ \isavar{sMem}\ \isavar{sAll}\ \isavar{u}{\isacharparenright}{\kern0pt}{\isasymrbrakk}\ {\isasymLongrightarrow}\ \isavar{ent}\ \isavar{{\isasymDelta}}\ {\isacharparenleft}{\kern0pt}\isavar{sMem}\ {\isacharparenleft}{\kern0pt}\isaconst{gml{\isacharunderscore}{\kern0pt}nat{\isachardot}{\kern0pt}gml{\isacharunderscore}{\kern0pt}N}\ \isavar{sMem}\ \isavar{sAll}\ \isavar{sEmp}\ \isavar{sPair}\ \isavar{sUni}\ \isavar{sPow}\ \isavar{sSep}\ \isavar{sOmg}{\isacharparenright}{\kern0pt}\ \isavar{u}{\isacharparenright}{\kern0pt}}%
}%
\SNIP{Hybrids-Paper-Statements:thm:gml-usets-El-closed+1-0}{%
\isakeywordONE{thm}\isamarkupfalse%
\ gml{\isacharunderscore}{\kern0pt}usets{\isacharunderscore}{\kern0pt}El{\isacharunderscore}{\kern0pt}closed%
\isanewline%
}%
\SNIP{Hybrids-Paper-Statements:thm:gml-usets-El-closed+1-1}{%
\isa{{\isasymlbrakk}\isaconst{gml{\isacharunderscore}{\kern0pt}nat}\ \isavar{sS}\ \isavar{sEq}\ \isavar{sMem}\ \isavar{sAll}\ \isavar{W}\ \isavar{HS}\ \isavar{ent}\ \isavar{sEmp}\ \isavar{sPair}\ \isavar{sUni}\ \isavar{sPow}\ \isavar{sSep}\ \isavar{sRep}\ \isavar{sOmg}{\isacharsemicolon}{\kern0pt}\ \isaconst{gml{\isacharunderscore}{\kern0pt}uder}\ {\isacharparenleft}{\kern0pt}\isaconst{gmluJEl}\ {\isacharbrackleft}{\kern0pt}{\isacharbrackright}{\kern0pt}\ \isavar{a}\ \isavar{A}{\isacharparenright}{\kern0pt}{\isacharsemicolon}{\kern0pt}\ \isaconst{wfcW}\ \isavar{W}\ \isavar{{\isasymDelta}}{\isacharsemicolon}{\kern0pt}\ {\isasymAnd}\isabound{{\isasymphi}}{\isachardot}{\kern0pt}\ \isavar{ent}\ {\isacharparenleft}{\kern0pt}\isaconst{gml{\isacharunderscore}{\kern0pt}nat{\isachardot}{\kern0pt}gml{\isacharunderscore}{\kern0pt}uB{\isadigit{0}}}\ \isavar{sS}\ \isavar{sEq}\ \isavar{sMem}\ \isavar{sAll}{\isacharparenright}{\kern0pt}\ \isabound{{\isasymphi}}\ {\isasymLongrightarrow}\ \isavar{ent}\ \isavar{{\isasymDelta}}\ \isabound{{\isasymphi}}{\isasymrbrakk}\ {\isasymLongrightarrow}\ \isavar{ent}\ \isavar{{\isasymDelta}}\ {\isacharparenleft}{\kern0pt}\isavar{sS}\ {\isacharparenleft}{\kern0pt}\isaconst{gml{\isacharunderscore}{\kern0pt}ufsig{\isachardot}{\kern0pt}gml{\isacharunderscore}{\kern0pt}ucT}\ {\isacharparenleft}{\kern0pt}\isaconst{gml{\isacharunderscore}{\kern0pt}pib{\isachardot}{\kern0pt}gml{\isacharunderscore}{\kern0pt}pi}\ \isavar{sEq}\ \isavar{sMem}\ \isavar{sAll}\ \isavar{sPair}\ \isavar{sUni}\ \isavar{sPow}\ \isavar{sSep}\ \isavar{sRep}{\isacharparenright}{\kern0pt}\ {\isacharparenleft}{\kern0pt}\isaconst{gml{\isacharunderscore}{\kern0pt}pib{\isachardot}{\kern0pt}gml{\isacharunderscore}{\kern0pt}sig}\ \isavar{sPair}\ \isavar{sUni}\ \isavar{sRep}{\isacharparenright}{\kern0pt}\ {\isacharparenleft}{\kern0pt}\isaconst{gml{\isacharunderscore}{\kern0pt}pib{\isachardot}{\kern0pt}gml{\isacharunderscore}{\kern0pt}plus}\ \isavar{sEmp}\ \isavar{sPair}\ \isavar{sUni}\ \isavar{sRep}{\isacharparenright}{\kern0pt}\ {\isacharparenleft}{\kern0pt}{\isasymlambda}\isabound{a}{\isachardot}{\kern0pt}\ \isaconst{gml{\isacharunderscore}{\kern0pt}pib{\isachardot}{\kern0pt}gml{\isacharunderscore}{\kern0pt}idS}\ \isavar{sEq}\ \isavar{sEmp}\ \isavar{sPair}\ \isavar{sSep}{\isacharparenright}{\kern0pt}\ {\isacharparenleft}{\kern0pt}\isaconst{gml{\isacharunderscore}{\kern0pt}pib{\isachardot}{\kern0pt}gml{\isacharunderscore}{\kern0pt}vn}\ \isavar{sEmp}\ \isavar{sPair}\ \isavar{sUni}{\isacharparenright}{\kern0pt}\ {\isacharparenleft}{\kern0pt}\isaconst{gml{\isacharunderscore}{\kern0pt}nat{\isachardot}{\kern0pt}gml{\isacharunderscore}{\kern0pt}N}\ \isavar{sMem}\ \isavar{sAll}\ \isavar{sEmp}\ \isavar{sPair}\ \isavar{sUni}\ \isavar{sPow}\ \isavar{sSep}\ \isavar{sOmg}{\isacharparenright}{\kern0pt}\ {\isacharparenleft}{\kern0pt}\isaconst{gml{\isacharunderscore}{\kern0pt}pib{\isachardot}{\kern0pt}gml{\isacharunderscore}{\kern0pt}lam}\ \isavar{sPair}\ \isavar{sRep}{\isacharparenright}{\kern0pt}\ {\isacharparenleft}{\kern0pt}\isaconst{gml{\isacharunderscore}{\kern0pt}pib{\isachardot}{\kern0pt}gml{\isacharunderscore}{\kern0pt}app}\ \isavar{sMem}\ \isavar{sPair}\ \isavar{sUni}\ \isavar{sSep}{\isacharparenright}{\kern0pt}\ {\isacharparenleft}{\kern0pt}\isaconst{gml{\isacharunderscore}{\kern0pt}pib{\isachardot}{\kern0pt}gml{\isacharunderscore}{\kern0pt}kp}\ \isavar{sPair}{\isacharparenright}{\kern0pt}\ {\isacharparenleft}{\kern0pt}{\isasymlambda}\isabound{C}{\isachardot}{\kern0pt}\ \isaconst{gml{\isacharunderscore}{\kern0pt}pib{\isachardot}{\kern0pt}gml{\isacharunderscore}{\kern0pt}split}\ \isavar{sEq}\ \isavar{sMem}\ \isavar{sPair}\ \isavar{sUni}\ \isavar{sSep}{\isacharparenright}{\kern0pt}\ {\isacharparenleft}{\kern0pt}\isaconst{gml{\isacharunderscore}{\kern0pt}pib{\isachardot}{\kern0pt}gml{\isacharunderscore}{\kern0pt}inl}\ \isavar{sEmp}\ \isavar{sPair}{\isacharparenright}{\kern0pt}\ {\isacharparenleft}{\kern0pt}\isaconst{gml{\isacharunderscore}{\kern0pt}pib{\isachardot}{\kern0pt}gml{\isacharunderscore}{\kern0pt}inr}\ \isavar{sEmp}\ \isavar{sPair}{\isacharparenright}{\kern0pt}\ {\isacharparenleft}{\kern0pt}{\isasymlambda}\isabound{C}{\isachardot}{\kern0pt}\ \isaconst{gml{\isacharunderscore}{\kern0pt}pib{\isachardot}{\kern0pt}gml{\isacharunderscore}{\kern0pt}case}\ \isavar{sEq}\ \isavar{sMem}\ \isavar{sEmp}\ \isavar{sPair}\ \isavar{sUni}\ \isavar{sSep}\ \isavar{sRep}{\isacharparenright}{\kern0pt}\ \isavar{sEmp}\ {\isacharparenleft}{\kern0pt}{\isasymlambda}\isabound{k}{\isachardot}{\kern0pt}\ \isaconst{gml{\isacharunderscore}{\kern0pt}pib{\isachardot}{\kern0pt}gml{\isacharunderscore}{\kern0pt}vn}\ \isavar{sEmp}\ \isavar{sPair}\ \isavar{sUni}{\isacharparenright}{\kern0pt}\ {\isacharparenleft}{\kern0pt}{\isasymlambda}\isabound{k}\ \isabound{C}{\isachardot}{\kern0pt}\ \isaconst{gml{\isacharunderscore}{\kern0pt}pib{\isachardot}{\kern0pt}gml{\isacharunderscore}{\kern0pt}fr}\ \isavar{sEq}\ \isavar{sEmp}\ \isavar{sPair}\ \isavar{sUni}\ \isavar{sSep}\ \isavar{sRep}\ {\isadigit{0}}{\isacharparenright}{\kern0pt}\ \isavar{sEmp}\ {\isacharparenleft}{\kern0pt}\isaconst{gml{\isacharunderscore}{\kern0pt}pib{\isachardot}{\kern0pt}gml{\isacharunderscore}{\kern0pt}suc}\ \isavar{sPair}\ \isavar{sUni}{\isacharparenright}{\kern0pt}\ {\isacharparenleft}{\kern0pt}\isaconst{gml{\isacharunderscore}{\kern0pt}nat{\isachardot}{\kern0pt}gml{\isacharunderscore}{\kern0pt}ttrec}\ \isavar{sMem}\ \isavar{sAll}\ \isavar{sEmp}\ \isavar{sPair}\ \isavar{sUni}\ \isavar{sPow}\ \isavar{sSep}\ \isavar{sRep}\ \isavar{sOmg}{\isacharparenright}{\kern0pt}\ \isaconst{trmVar}\ \isactrlbold v\isactrlsub {\isadigit{0}}\ \isavar{A}{\isacharparenright}{\kern0pt}{\isacharparenright}{\kern0pt}\isasep\isanewline%
}%
\SNIP{Hybrids-Paper-Statements:thm:gml-usets-El-closed+1-2}{%
{\isasymlbrakk}\isaconst{gml{\isacharunderscore}{\kern0pt}nat}\ \isavar{sS}\ \isavar{sEq}\ \isavar{sMem}\ \isavar{sAll}\ \isavar{W}\ \isavar{HS}\ \isavar{ent}\ \isavar{sEmp}\ \isavar{sPair}\ \isavar{sUni}\ \isavar{sPow}\ \isavar{sSep}\ \isavar{sRep}\ \isavar{sOmg}{\isacharsemicolon}{\kern0pt}\ \isaconst{gml{\isacharunderscore}{\kern0pt}uder}\ {\isacharparenleft}{\kern0pt}\isaconst{gmluJEl}\ {\isacharbrackleft}{\kern0pt}{\isacharbrackright}{\kern0pt}\ \isavar{a}\ \isavar{A}{\isacharparenright}{\kern0pt}{\isacharsemicolon}{\kern0pt}\ \isaconst{wfcW}\ \isavar{W}\ \isavar{{\isasymDelta}}{\isacharsemicolon}{\kern0pt}\ {\isasymAnd}\isabound{{\isasymphi}}{\isachardot}{\kern0pt}\ \isavar{ent}\ {\isacharparenleft}{\kern0pt}\isaconst{gml{\isacharunderscore}{\kern0pt}nat{\isachardot}{\kern0pt}gml{\isacharunderscore}{\kern0pt}uB{\isadigit{0}}}\ \isavar{sS}\ \isavar{sEq}\ \isavar{sMem}\ \isavar{sAll}{\isacharparenright}{\kern0pt}\ \isabound{{\isasymphi}}\ {\isasymLongrightarrow}\ \isavar{ent}\ \isavar{{\isasymDelta}}\ \isabound{{\isasymphi}}{\isasymrbrakk}\ {\isasymLongrightarrow}\ \isavar{ent}\ \isavar{{\isasymDelta}}\ {\isacharparenleft}{\kern0pt}\isavar{sMem}\ {\isacharparenleft}{\kern0pt}\isaconst{gml{\isacharunderscore}{\kern0pt}ufsig{\isachardot}{\kern0pt}gml{\isacharunderscore}{\kern0pt}ucO}\ {\isacharparenleft}{\kern0pt}\isaconst{gml{\isacharunderscore}{\kern0pt}pib{\isachardot}{\kern0pt}gml{\isacharunderscore}{\kern0pt}pi}\ \isavar{sEq}\ \isavar{sMem}\ \isavar{sAll}\ \isavar{sPair}\ \isavar{sUni}\ \isavar{sPow}\ \isavar{sSep}\ \isavar{sRep}{\isacharparenright}{\kern0pt}\ {\isacharparenleft}{\kern0pt}\isaconst{gml{\isacharunderscore}{\kern0pt}pib{\isachardot}{\kern0pt}gml{\isacharunderscore}{\kern0pt}sig}\ \isavar{sPair}\ \isavar{sUni}\ \isavar{sRep}{\isacharparenright}{\kern0pt}\ {\isacharparenleft}{\kern0pt}\isaconst{gml{\isacharunderscore}{\kern0pt}pib{\isachardot}{\kern0pt}gml{\isacharunderscore}{\kern0pt}plus}\ \isavar{sEmp}\ \isavar{sPair}\ \isavar{sUni}\ \isavar{sRep}{\isacharparenright}{\kern0pt}\ {\isacharparenleft}{\kern0pt}{\isasymlambda}\isabound{a}{\isachardot}{\kern0pt}\ \isaconst{gml{\isacharunderscore}{\kern0pt}pib{\isachardot}{\kern0pt}gml{\isacharunderscore}{\kern0pt}idS}\ \isavar{sEq}\ \isavar{sEmp}\ \isavar{sPair}\ \isavar{sSep}{\isacharparenright}{\kern0pt}\ {\isacharparenleft}{\kern0pt}\isaconst{gml{\isacharunderscore}{\kern0pt}pib{\isachardot}{\kern0pt}gml{\isacharunderscore}{\kern0pt}vn}\ \isavar{sEmp}\ \isavar{sPair}\ \isavar{sUni}{\isacharparenright}{\kern0pt}\ {\isacharparenleft}{\kern0pt}\isaconst{gml{\isacharunderscore}{\kern0pt}nat{\isachardot}{\kern0pt}gml{\isacharunderscore}{\kern0pt}N}\ \isavar{sMem}\ \isavar{sAll}\ \isavar{sEmp}\ \isavar{sPair}\ \isavar{sUni}\ \isavar{sPow}\ \isavar{sSep}\ \isavar{sOmg}{\isacharparenright}{\kern0pt}\ {\isacharparenleft}{\kern0pt}\isaconst{gml{\isacharunderscore}{\kern0pt}pib{\isachardot}{\kern0pt}gml{\isacharunderscore}{\kern0pt}lam}\ \isavar{sPair}\ \isavar{sRep}{\isacharparenright}{\kern0pt}\ {\isacharparenleft}{\kern0pt}\isaconst{gml{\isacharunderscore}{\kern0pt}pib{\isachardot}{\kern0pt}gml{\isacharunderscore}{\kern0pt}app}\ \isavar{sMem}\ \isavar{sPair}\ \isavar{sUni}\ \isavar{sSep}{\isacharparenright}{\kern0pt}\ {\isacharparenleft}{\kern0pt}\isaconst{gml{\isacharunderscore}{\kern0pt}pib{\isachardot}{\kern0pt}gml{\isacharunderscore}{\kern0pt}kp}\ \isavar{sPair}{\isacharparenright}{\kern0pt}\ {\isacharparenleft}{\kern0pt}{\isasymlambda}\isabound{C}{\isachardot}{\kern0pt}\ \isaconst{gml{\isacharunderscore}{\kern0pt}pib{\isachardot}{\kern0pt}gml{\isacharunderscore}{\kern0pt}split}\ \isavar{sEq}\ \isavar{sMem}\ \isavar{sPair}\ \isavar{sUni}\ \isavar{sSep}{\isacharparenright}{\kern0pt}\ {\isacharparenleft}{\kern0pt}\isaconst{gml{\isacharunderscore}{\kern0pt}pib{\isachardot}{\kern0pt}gml{\isacharunderscore}{\kern0pt}inl}\ \isavar{sEmp}\ \isavar{sPair}{\isacharparenright}{\kern0pt}\ {\isacharparenleft}{\kern0pt}\isaconst{gml{\isacharunderscore}{\kern0pt}pib{\isachardot}{\kern0pt}gml{\isacharunderscore}{\kern0pt}inr}\ \isavar{sEmp}\ \isavar{sPair}{\isacharparenright}{\kern0pt}\ {\isacharparenleft}{\kern0pt}{\isasymlambda}\isabound{C}{\isachardot}{\kern0pt}\ \isaconst{gml{\isacharunderscore}{\kern0pt}pib{\isachardot}{\kern0pt}gml{\isacharunderscore}{\kern0pt}case}\ \isavar{sEq}\ \isavar{sMem}\ \isavar{sEmp}\ \isavar{sPair}\ \isavar{sUni}\ \isavar{sSep}\ \isavar{sRep}{\isacharparenright}{\kern0pt}\ \isavar{sEmp}\ {\isacharparenleft}{\kern0pt}{\isasymlambda}\isabound{k}{\isachardot}{\kern0pt}\ \isaconst{gml{\isacharunderscore}{\kern0pt}pib{\isachardot}{\kern0pt}gml{\isacharunderscore}{\kern0pt}vn}\ \isavar{sEmp}\ \isavar{sPair}\ \isavar{sUni}{\isacharparenright}{\kern0pt}\ {\isacharparenleft}{\kern0pt}{\isasymlambda}\isabound{k}\ \isabound{C}{\isachardot}{\kern0pt}\ \isaconst{gml{\isacharunderscore}{\kern0pt}pib{\isachardot}{\kern0pt}gml{\isacharunderscore}{\kern0pt}fr}\ \isavar{sEq}\ \isavar{sEmp}\ \isavar{sPair}\ \isavar{sUni}\ \isavar{sSep}\ \isavar{sRep}\ {\isadigit{0}}{\isacharparenright}{\kern0pt}\ \isavar{sEmp}\ {\isacharparenleft}{\kern0pt}\isaconst{gml{\isacharunderscore}{\kern0pt}pib{\isachardot}{\kern0pt}gml{\isacharunderscore}{\kern0pt}suc}\ \isavar{sPair}\ \isavar{sUni}{\isacharparenright}{\kern0pt}\ {\isacharparenleft}{\kern0pt}\isaconst{gml{\isacharunderscore}{\kern0pt}nat{\isachardot}{\kern0pt}gml{\isacharunderscore}{\kern0pt}ttrec}\ \isavar{sMem}\ \isavar{sAll}\ \isavar{sEmp}\ \isavar{sPair}\ \isavar{sUni}\ \isavar{sPow}\ \isavar{sSep}\ \isavar{sRep}\ \isavar{sOmg}{\isacharparenright}{\kern0pt}\ \isaconst{trmVar}\ \isactrlbold v\isactrlsub {\isadigit{0}}\ \isavar{a}{\isacharparenright}{\kern0pt}\ {\isacharparenleft}{\kern0pt}\isaconst{gml{\isacharunderscore}{\kern0pt}ufsig{\isachardot}{\kern0pt}gml{\isacharunderscore}{\kern0pt}ucT}\ {\isacharparenleft}{\kern0pt}\isaconst{gml{\isacharunderscore}{\kern0pt}pib{\isachardot}{\kern0pt}gml{\isacharunderscore}{\kern0pt}pi}\ \isavar{sEq}\ \isavar{sMem}\ \isavar{sAll}\ \isavar{sPair}\ \isavar{sUni}\ \isavar{sPow}\ \isavar{sSep}\ \isavar{sRep}{\isacharparenright}{\kern0pt}\ {\isacharparenleft}{\kern0pt}\isaconst{gml{\isacharunderscore}{\kern0pt}pib{\isachardot}{\kern0pt}gml{\isacharunderscore}{\kern0pt}sig}\ \isavar{sPair}\ \isavar{sUni}\ \isavar{sRep}{\isacharparenright}{\kern0pt}\ {\isacharparenleft}{\kern0pt}\isaconst{gml{\isacharunderscore}{\kern0pt}pib{\isachardot}{\kern0pt}gml{\isacharunderscore}{\kern0pt}plus}\ \isavar{sEmp}\ \isavar{sPair}\ \isavar{sUni}\ \isavar{sRep}{\isacharparenright}{\kern0pt}\ {\isacharparenleft}{\kern0pt}{\isasymlambda}\isabound{a}{\isachardot}{\kern0pt}\ \isaconst{gml{\isacharunderscore}{\kern0pt}pib{\isachardot}{\kern0pt}gml{\isacharunderscore}{\kern0pt}idS}\ \isavar{sEq}\ \isavar{sEmp}\ \isavar{sPair}\ \isavar{sSep}{\isacharparenright}{\kern0pt}\ {\isacharparenleft}{\kern0pt}\isaconst{gml{\isacharunderscore}{\kern0pt}pib{\isachardot}{\kern0pt}gml{\isacharunderscore}{\kern0pt}vn}\ \isavar{sEmp}\ \isavar{sPair}\ \isavar{sUni}{\isacharparenright}{\kern0pt}\ {\isacharparenleft}{\kern0pt}\isaconst{gml{\isacharunderscore}{\kern0pt}nat{\isachardot}{\kern0pt}gml{\isacharunderscore}{\kern0pt}N}\ \isavar{sMem}\ \isavar{sAll}\ \isavar{sEmp}\ \isavar{sPair}\ \isavar{sUni}\ \isavar{sPow}\ \isavar{sSep}\ \isavar{sOmg}{\isacharparenright}{\kern0pt}\ {\isacharparenleft}{\kern0pt}\isaconst{gml{\isacharunderscore}{\kern0pt}pib{\isachardot}{\kern0pt}gml{\isacharunderscore}{\kern0pt}lam}\ \isavar{sPair}\ \isavar{sRep}{\isacharparenright}{\kern0pt}\ {\isacharparenleft}{\kern0pt}\isaconst{gml{\isacharunderscore}{\kern0pt}pib{\isachardot}{\kern0pt}gml{\isacharunderscore}{\kern0pt}app}\ \isavar{sMem}\ \isavar{sPair}\ \isavar{sUni}\ \isavar{sSep}{\isacharparenright}{\kern0pt}\ {\isacharparenleft}{\kern0pt}\isaconst{gml{\isacharunderscore}{\kern0pt}pib{\isachardot}{\kern0pt}gml{\isacharunderscore}{\kern0pt}kp}\ \isavar{sPair}{\isacharparenright}{\kern0pt}\ {\isacharparenleft}{\kern0pt}{\isasymlambda}\isabound{C}{\isachardot}{\kern0pt}\ \isaconst{gml{\isacharunderscore}{\kern0pt}pib{\isachardot}{\kern0pt}gml{\isacharunderscore}{\kern0pt}split}\ \isavar{sEq}\ \isavar{sMem}\ \isavar{sPair}\ \isavar{sUni}\ \isavar{sSep}{\isacharparenright}{\kern0pt}\ {\isacharparenleft}{\kern0pt}\isaconst{gml{\isacharunderscore}{\kern0pt}pib{\isachardot}{\kern0pt}gml{\isacharunderscore}{\kern0pt}inl}\ \isavar{sEmp}\ \isavar{sPair}{\isacharparenright}{\kern0pt}\ {\isacharparenleft}{\kern0pt}\isaconst{gml{\isacharunderscore}{\kern0pt}pib{\isachardot}{\kern0pt}gml{\isacharunderscore}{\kern0pt}inr}\ \isavar{sEmp}\ \isavar{sPair}{\isacharparenright}{\kern0pt}\ {\isacharparenleft}{\kern0pt}{\isasymlambda}\isabound{C}{\isachardot}{\kern0pt}\ \isaconst{gml{\isacharunderscore}{\kern0pt}pib{\isachardot}{\kern0pt}gml{\isacharunderscore}{\kern0pt}case}\ \isavar{sEq}\ \isavar{sMem}\ \isavar{sEmp}\ \isavar{sPair}\ \isavar{sUni}\ \isavar{sSep}\ \isavar{sRep}{\isacharparenright}{\kern0pt}\ \isavar{sEmp}\ {\isacharparenleft}{\kern0pt}{\isasymlambda}\isabound{k}{\isachardot}{\kern0pt}\ \isaconst{gml{\isacharunderscore}{\kern0pt}pib{\isachardot}{\kern0pt}gml{\isacharunderscore}{\kern0pt}vn}\ \isavar{sEmp}\ \isavar{sPair}\ \isavar{sUni}{\isacharparenright}{\kern0pt}\ {\isacharparenleft}{\kern0pt}{\isasymlambda}\isabound{k}\ \isabound{C}{\isachardot}{\kern0pt}\ \isaconst{gml{\isacharunderscore}{\kern0pt}pib{\isachardot}{\kern0pt}gml{\isacharunderscore}{\kern0pt}fr}\ \isavar{sEq}\ \isavar{sEmp}\ \isavar{sPair}\ \isavar{sUni}\ \isavar{sSep}\ \isavar{sRep}\ {\isadigit{0}}{\isacharparenright}{\kern0pt}\ \isavar{sEmp}\ {\isacharparenleft}{\kern0pt}\isaconst{gml{\isacharunderscore}{\kern0pt}pib{\isachardot}{\kern0pt}gml{\isacharunderscore}{\kern0pt}suc}\ \isavar{sPair}\ \isavar{sUni}{\isacharparenright}{\kern0pt}\ {\isacharparenleft}{\kern0pt}\isaconst{gml{\isacharunderscore}{\kern0pt}nat{\isachardot}{\kern0pt}gml{\isacharunderscore}{\kern0pt}ttrec}\ \isavar{sMem}\ \isavar{sAll}\ \isavar{sEmp}\ \isavar{sPair}\ \isavar{sUni}\ \isavar{sPow}\ \isavar{sSep}\ \isavar{sRep}\ \isavar{sOmg}{\isacharparenright}{\kern0pt}\ \isaconst{trmVar}\ \isactrlbold v\isactrlsub {\isadigit{0}}\ \isavar{A}{\isacharparenright}{\kern0pt}{\isacharparenright}{\kern0pt}}%
}%
\SNIP{Hybrids-Paper-Statements:thm:gpg-sepN-eq-dec+1-0}{%
\isakeywordONE{thm}\isamarkupfalse%
\ gpg{\isacharunderscore}{\kern0pt}sepN{\isacharunderscore}{\kern0pt}eq{\isacharunderscore}{\kern0pt}dec%
\isanewline%
}%
\SNIP{Hybrids-Paper-Statements:thm:gpg-sepN-eq-dec+1-1}{%
\isa{{\isasymlbrakk}\isaconst{gml{\isacharunderscore}{\kern0pt}nat}\ \isavar{sS}\ \isavar{sEq}\ \isavar{sMem}\ \isavar{sAll}\ \isavar{W}\ \isavar{HS}\ \isavar{ent}\ \isavar{sEmp}\ \isavar{sPair}\ \isavar{sUni}\ \isavar{sPow}\ \isavar{sSep}\ \isavar{sRep}\ \isavar{sOmg}{\isacharsemicolon}{\kern0pt}\ \isaconst{wfcW}\ \isavar{W}\ \isavar{{\isasymDelta}}{\isacharsemicolon}{\kern0pt}\ \isavar{W}\ \isavar{f}{\isacharsemicolon}{\kern0pt}\ {\isasymAnd}\isabound{{\isasymDelta}{\isacharprime}{\kern0pt}}\ \isabound{x}{\isachardot}{\kern0pt}\ {\isasymlbrakk}\isaconst{wfcW}\ \isavar{W}\ \isabound{{\isasymDelta}{\isacharprime}{\kern0pt}}{\isacharsemicolon}{\kern0pt}\ {\isasymAnd}\isabound{{\isasymphi}}{\isachardot}{\kern0pt}\ \isavar{ent}\ \isavar{{\isasymDelta}}\ \isabound{{\isasymphi}}\ {\isasymLongrightarrow}\ \isavar{ent}\ \isabound{{\isasymDelta}{\isacharprime}{\kern0pt}}\ \isabound{{\isasymphi}}{\isacharsemicolon}{\kern0pt}\ \isavar{ent}\ \isabound{{\isasymDelta}{\isacharprime}{\kern0pt}}\ {\isacharparenleft}{\kern0pt}\isavar{sS}\ \isabound{x}{\isacharparenright}{\kern0pt}{\isacharsemicolon}{\kern0pt}\ \isavar{ent}\ \isabound{{\isasymDelta}{\isacharprime}{\kern0pt}}\ {\isacharparenleft}{\kern0pt}\isavar{sMem}\ \isabound{x}\ {\isacharparenleft}{\kern0pt}\isaconst{gml{\isacharunderscore}{\kern0pt}nat{\isachardot}{\kern0pt}gml{\isacharunderscore}{\kern0pt}N}\ \isavar{sMem}\ \isavar{sAll}\ \isavar{sEmp}\ \isavar{sPair}\ \isavar{sUni}\ \isavar{sPow}\ \isavar{sSep}\ \isavar{sOmg}{\isacharparenright}{\kern0pt}{\isacharparenright}{\kern0pt}{\isasymrbrakk}\ {\isasymLongrightarrow}\ \isavar{ent}\ \isabound{{\isasymDelta}{\isacharprime}{\kern0pt}}\ {\isacharparenleft}{\kern0pt}\isavar{f}\ \isactrlbold {\isasymcdot}\ \isabound{x}\ \isactrlbold B{\isacharparenright}{\kern0pt}{\isasymrbrakk}\ {\isasymLongrightarrow}\ \isavar{ent}\ \isavar{{\isasymDelta}}\ {\isacharparenleft}{\kern0pt}\isavar{sS}\ {\isacharparenleft}{\kern0pt}\isavar{sSep}\ {\isacharparenleft}{\kern0pt}\isaconst{gml{\isacharunderscore}{\kern0pt}nat{\isachardot}{\kern0pt}gml{\isacharunderscore}{\kern0pt}N}\ \isavar{sMem}\ \isavar{sAll}\ \isavar{sEmp}\ \isavar{sPair}\ \isavar{sUni}\ \isavar{sPow}\ \isavar{sSep}\ \isavar{sOmg}{\isacharparenright}{\kern0pt}\ \isavar{f}{\isacharparenright}{\kern0pt}{\isacharparenright}{\kern0pt}\isasep\isanewline%
}%
\SNIP{Hybrids-Paper-Statements:thm:gpg-sepN-eq-dec+1-2}{%
{\isasymlbrakk}\isaconst{gml{\isacharunderscore}{\kern0pt}nat}\ \isavar{sS}\ \isavar{sEq}\ \isavar{sMem}\ \isavar{sAll}\ \isavar{W}\ \isavar{HS}\ \isavar{ent}\ \isavar{sEmp}\ \isavar{sPair}\ \isavar{sUni}\ \isavar{sPow}\ \isavar{sSep}\ \isavar{sRep}\ \isavar{sOmg}{\isacharsemicolon}{\kern0pt}\ \isaconst{wfcW}\ \isavar{W}\ \isavar{{\isasymDelta}}{\isacharsemicolon}{\kern0pt}\ \isavar{W}\ \isavar{f}{\isacharsemicolon}{\kern0pt}\ {\isasymAnd}\isabound{{\isasymDelta}{\isacharprime}{\kern0pt}}\ \isabound{x}{\isachardot}{\kern0pt}\ {\isasymlbrakk}\isaconst{wfcW}\ \isavar{W}\ \isabound{{\isasymDelta}{\isacharprime}{\kern0pt}}{\isacharsemicolon}{\kern0pt}\ {\isasymAnd}\isabound{{\isasymphi}}{\isachardot}{\kern0pt}\ \isavar{ent}\ \isavar{{\isasymDelta}}\ \isabound{{\isasymphi}}\ {\isasymLongrightarrow}\ \isavar{ent}\ \isabound{{\isasymDelta}{\isacharprime}{\kern0pt}}\ \isabound{{\isasymphi}}{\isacharsemicolon}{\kern0pt}\ \isavar{ent}\ \isabound{{\isasymDelta}{\isacharprime}{\kern0pt}}\ {\isacharparenleft}{\kern0pt}\isavar{sS}\ \isabound{x}{\isacharparenright}{\kern0pt}{\isacharsemicolon}{\kern0pt}\ \isavar{ent}\ \isabound{{\isasymDelta}{\isacharprime}{\kern0pt}}\ {\isacharparenleft}{\kern0pt}\isavar{sMem}\ \isabound{x}\ {\isacharparenleft}{\kern0pt}\isaconst{gml{\isacharunderscore}{\kern0pt}nat{\isachardot}{\kern0pt}gml{\isacharunderscore}{\kern0pt}N}\ \isavar{sMem}\ \isavar{sAll}\ \isavar{sEmp}\ \isavar{sPair}\ \isavar{sUni}\ \isavar{sPow}\ \isavar{sSep}\ \isavar{sOmg}{\isacharparenright}{\kern0pt}{\isacharparenright}{\kern0pt}{\isasymrbrakk}\ {\isasymLongrightarrow}\ \isavar{ent}\ \isabound{{\isasymDelta}{\isacharprime}{\kern0pt}}\ {\isacharparenleft}{\kern0pt}\isavar{f}\ \isactrlbold {\isasymcdot}\ \isabound{x}\ \isactrlbold B{\isacharparenright}{\kern0pt}{\isasymrbrakk}\ {\isasymLongrightarrow}\ \isavar{ent}\ \isavar{{\isasymDelta}}\ {\isacharparenleft}{\kern0pt}\isavar{sEq}\ {\isacharparenleft}{\kern0pt}\isavar{sSep}\ {\isacharparenleft}{\kern0pt}\isaconst{gml{\isacharunderscore}{\kern0pt}nat{\isachardot}{\kern0pt}gml{\isacharunderscore}{\kern0pt}N}\ \isavar{sMem}\ \isavar{sAll}\ \isavar{sEmp}\ \isavar{sPair}\ \isavar{sUni}\ \isavar{sPow}\ \isavar{sSep}\ \isavar{sOmg}{\isacharparenright}{\kern0pt}\ \isavar{f}{\isacharparenright}{\kern0pt}\ {\isacharparenleft}{\kern0pt}\isaconst{gml{\isacharunderscore}{\kern0pt}nat{\isachardot}{\kern0pt}gml{\isacharunderscore}{\kern0pt}N}\ \isavar{sMem}\ \isavar{sAll}\ \isavar{sEmp}\ \isavar{sPair}\ \isavar{sUni}\ \isavar{sPow}\ \isavar{sSep}\ \isavar{sOmg}{\isacharparenright}{\kern0pt}\ \isactrlbold B{\isacharparenright}{\kern0pt}}%
}%
\SNIP{Hybrids-Paper-Statements:context:gml-pib+3-0}{%
\isakeywordONE{context}\isamarkupfalse%
\ gml{\isacharunderscore}{\kern0pt}pib%
}%
\SNIP{Hybrids-Paper-Statements:thm:gml-Univ0-pure+1-0}{%
\isakeywordONE{thm}\isamarkupfalse%
\ gml{\isacharunderscore}{\kern0pt}Univ{\isadigit{0}}{\isacharunderscore}{\kern0pt}pure%
\isanewline%
}%
\SNIP{Hybrids-Paper-Statements:thm:gml-Univ0-pure+1-1}{%
\isa{\isaconst{gml{\isacharunderscore}{\kern0pt}pib}\ \isavar{sS}\ \isavar{sEq}\ \isavar{sMem}\ \isavar{sAll}\ \isavar{W}\ \isavar{HS}\ \isavar{ent}\ \isavar{sEmp}\ \isavar{sPair}\ \isavar{sUni}\ \isavar{sPow}\ \isavar{sSep}\ \isavar{sRep}\ {\isasymLongrightarrow}\ \isaconst{gset{\isacharunderscore}{\kern0pt}ops{\isachardot}{\kern0pt}pure{\isacharunderscore}{\kern0pt}fm}\ \isavar{sEq}\ \isavar{sMem}\ \isavar{sAll}\ {\isacharparenleft}{\kern0pt}\isaconst{Suc}\ {\isadigit{0}}{\isacharparenright}{\kern0pt}\ {\isacharparenleft}{\kern0pt}\isaconst{gset{\isacharunderscore}{\kern0pt}ops{\isachardot}{\kern0pt}gml{\isacharunderscore}{\kern0pt}Univ{\isadigit{0}}}\ \isavar{sEq}\ \isavar{sMem}\ \isavar{sAll}\ \isactrlbold v\isactrlsub {\isadigit{0}}{\isacharparenright}{\kern0pt}}%
}%
\SNIP{Hybrids-Paper-Statements:thm:gml-app-cong+1-0}{%
\isakeywordONE{thm}\isamarkupfalse%
\ gml{\isacharunderscore}{\kern0pt}app{\isacharunderscore}{\kern0pt}cong%
\isanewline%
}%
\SNIP{Hybrids-Paper-Statements:thm:gml-app-cong+1-1}{%
\isa{{\isasymlbrakk}\isaconst{gml{\isacharunderscore}{\kern0pt}pib}\ \isavar{sS}\ \isavar{sEq}\ \isavar{sMem}\ \isavar{sAll}\ \isavar{W}\ \isavar{HS}\ \isavar{ent}\ \isavar{sEmp}\ \isavar{sPair}\ \isavar{sUni}\ \isavar{sPow}\ \isavar{sSep}\ \isavar{sRep}{\isacharsemicolon}{\kern0pt}\ \isavar{ent}\ \isavar{{\isasymDelta}}\ {\isacharparenleft}{\kern0pt}\isavar{sEq}\ \isavar{f}\ \isavar{f{\isacharprime}{\kern0pt}}{\isacharparenright}{\kern0pt}{\isacharsemicolon}{\kern0pt}\ \isavar{ent}\ \isavar{{\isasymDelta}}\ {\isacharparenleft}{\kern0pt}\isavar{sEq}\ \isavar{x}\ \isavar{x{\isacharprime}{\kern0pt}}{\isacharparenright}{\kern0pt}{\isacharsemicolon}{\kern0pt}\ \isavar{ent}\ \isavar{{\isasymDelta}}\ {\isacharparenleft}{\kern0pt}\isavar{sS}\ {\isacharparenleft}{\kern0pt}\isaconst{gml{\isacharunderscore}{\kern0pt}pib{\isachardot}{\kern0pt}gml{\isacharunderscore}{\kern0pt}app}\ \isavar{sMem}\ \isavar{sPair}\ \isavar{sUni}\ \isavar{sSep}\ \isavar{f}\ \isavar{x}{\isacharparenright}{\kern0pt}{\isacharparenright}{\kern0pt}{\isasymrbrakk}\ {\isasymLongrightarrow}\ \isavar{ent}\ \isavar{{\isasymDelta}}\ {\isacharparenleft}{\kern0pt}\isavar{sEq}\ {\isacharparenleft}{\kern0pt}\isaconst{gml{\isacharunderscore}{\kern0pt}pib{\isachardot}{\kern0pt}gml{\isacharunderscore}{\kern0pt}app}\ \isavar{sMem}\ \isavar{sPair}\ \isavar{sUni}\ \isavar{sSep}\ \isavar{f}\ \isavar{x}{\isacharparenright}{\kern0pt}\ {\isacharparenleft}{\kern0pt}\isaconst{gml{\isacharunderscore}{\kern0pt}pib{\isachardot}{\kern0pt}gml{\isacharunderscore}{\kern0pt}app}\ \isavar{sMem}\ \isavar{sPair}\ \isavar{sUni}\ \isavar{sSep}\ \isavar{f{\isacharprime}{\kern0pt}}\ \isavar{x{\isacharprime}{\kern0pt}}{\isacharparenright}{\kern0pt}{\isacharparenright}{\kern0pt}}%
}%
\SNIP{Hybrids-Paper-Statements:thm:gml-app-mem+1-0}{%
\isakeywordONE{thm}\isamarkupfalse%
\ gml{\isacharunderscore}{\kern0pt}app{\isacharunderscore}{\kern0pt}mem%
\isanewline%
}%
\SNIP{Hybrids-Paper-Statements:thm:gml-app-mem+1-1}{%
\isa{{\isasymlbrakk}\isaconst{gml{\isacharunderscore}{\kern0pt}pib}\ \isavar{sS}\ \isavar{sEq}\ \isavar{sMem}\ \isavar{sAll}\ \isavar{W}\ \isavar{HS}\ \isavar{ent}\ \isavar{sEmp}\ \isavar{sPair}\ \isavar{sUni}\ \isavar{sPow}\ \isavar{sSep}\ \isavar{sRep}{\isacharsemicolon}{\kern0pt}\ \isaconst{wfcW}\ \isavar{W}\ \isavar{{\isasymDelta}}{\isacharsemicolon}{\kern0pt}\ \isavar{ent}\ \isavar{{\isasymDelta}}\ {\isacharparenleft}{\kern0pt}\isavar{sS}\ \isavar{a}{\isacharparenright}{\kern0pt}{\isacharsemicolon}{\kern0pt}\ \isavar{W}\ \isavar{b}{\isacharsemicolon}{\kern0pt}\ {\isasymAnd}\isabound{{\isasymDelta}{\isacharprime}{\kern0pt}}\ \isabound{x}{\isachardot}{\kern0pt}\ {\isasymlbrakk}\isaconst{wfcW}\ \isavar{W}\ \isabound{{\isasymDelta}{\isacharprime}{\kern0pt}}{\isacharsemicolon}{\kern0pt}\ {\isasymAnd}\isabound{{\isasymphi}}{\isachardot}{\kern0pt}\ \isavar{ent}\ \isavar{{\isasymDelta}}\ \isabound{{\isasymphi}}\ {\isasymLongrightarrow}\ \isavar{ent}\ \isabound{{\isasymDelta}{\isacharprime}{\kern0pt}}\ \isabound{{\isasymphi}}{\isacharsemicolon}{\kern0pt}\ \isavar{ent}\ \isabound{{\isasymDelta}{\isacharprime}{\kern0pt}}\ {\isacharparenleft}{\kern0pt}\isavar{sS}\ \isabound{x}{\isacharparenright}{\kern0pt}{\isacharsemicolon}{\kern0pt}\ \isavar{ent}\ \isabound{{\isasymDelta}{\isacharprime}{\kern0pt}}\ {\isacharparenleft}{\kern0pt}\isavar{sMem}\ \isabound{x}\ \isavar{a}{\isacharparenright}{\kern0pt}{\isasymrbrakk}\ {\isasymLongrightarrow}\ \isavar{ent}\ \isabound{{\isasymDelta}{\isacharprime}{\kern0pt}}\ {\isacharparenleft}{\kern0pt}\isavar{sS}\ {\isacharparenleft}{\kern0pt}\isaconst{bsub}\ \isabound{x}\ \isavar{b}{\isacharparenright}{\kern0pt}{\isacharparenright}{\kern0pt}{\isacharsemicolon}{\kern0pt}\ \isavar{ent}\ \isavar{{\isasymDelta}}\ {\isacharparenleft}{\kern0pt}\isavar{sMem}\ \isavar{f}\ {\isacharparenleft}{\kern0pt}\isaconst{gml{\isacharunderscore}{\kern0pt}pib{\isachardot}{\kern0pt}gml{\isacharunderscore}{\kern0pt}pi}\ \isavar{sEq}\ \isavar{sMem}\ \isavar{sAll}\ \isavar{sPair}\ \isavar{sUni}\ \isavar{sPow}\ \isavar{sSep}\ \isavar{sRep}\ \isavar{a}\ \isavar{b}{\isacharparenright}{\kern0pt}{\isacharparenright}{\kern0pt}{\isacharsemicolon}{\kern0pt}\ \isavar{ent}\ \isavar{{\isasymDelta}}\ {\isacharparenleft}{\kern0pt}\isavar{sS}\ \isavar{x}{\isacharparenright}{\kern0pt}{\isacharsemicolon}{\kern0pt}\ \isavar{ent}\ \isavar{{\isasymDelta}}\ {\isacharparenleft}{\kern0pt}\isavar{sMem}\ \isavar{x}\ \isavar{a}{\isacharparenright}{\kern0pt}{\isasymrbrakk}\ {\isasymLongrightarrow}\ \isavar{ent}\ \isavar{{\isasymDelta}}\ {\isacharparenleft}{\kern0pt}\isavar{sMem}\ {\isacharparenleft}{\kern0pt}\isaconst{gml{\isacharunderscore}{\kern0pt}pib{\isachardot}{\kern0pt}gml{\isacharunderscore}{\kern0pt}app}\ \isavar{sMem}\ \isavar{sPair}\ \isavar{sUni}\ \isavar{sSep}\ \isavar{f}\ \isavar{x}{\isacharparenright}{\kern0pt}\ {\isacharparenleft}{\kern0pt}\isaconst{bsub}\ \isavar{x}\ \isavar{b}{\isacharparenright}{\kern0pt}{\isacharparenright}{\kern0pt}}%
}%
\SNIP{Hybrids-Paper-Statements:thm:gml-app-val+1-0}{%
\isakeywordONE{thm}\isamarkupfalse%
\ gml{\isacharunderscore}{\kern0pt}app{\isacharunderscore}{\kern0pt}val%
\isanewline%
}%
\SNIP{Hybrids-Paper-Statements:thm:gml-app-val+1-1}{%
\isa{{\isasymlbrakk}\isaconst{gml{\isacharunderscore}{\kern0pt}pib}\ \isavar{sS}\ \isavar{sEq}\ \isavar{sMem}\ \isavar{sAll}\ \isavar{W}\ \isavar{HS}\ \isavar{ent}\ \isavar{sEmp}\ \isavar{sPair}\ \isavar{sUni}\ \isavar{sPow}\ \isavar{sSep}\ \isavar{sRep}{\isacharsemicolon}{\kern0pt}\ \isaconst{wfcW}\ \isavar{W}\ \isavar{{\isasymDelta}}{\isacharsemicolon}{\kern0pt}\ \isavar{ent}\ \isavar{{\isasymDelta}}\ {\isacharparenleft}{\kern0pt}\isavar{sS}\ \isavar{f}{\isacharparenright}{\kern0pt}{\isacharsemicolon}{\kern0pt}\ \isavar{ent}\ \isavar{{\isasymDelta}}\ {\isacharparenleft}{\kern0pt}\isaconst{gml{\isacharunderscore}{\kern0pt}pib{\isachardot}{\kern0pt}gml{\isacharunderscore}{\kern0pt}fun}\ \isavar{sEq}\ \isavar{sMem}\ \isavar{sAll}\ \isavar{sPair}\ \isavar{sUni}\ \isavar{a}\ \isavar{f}{\isacharparenright}{\kern0pt}{\isacharsemicolon}{\kern0pt}\ \isavar{ent}\ \isavar{{\isasymDelta}}\ {\isacharparenleft}{\kern0pt}\isavar{sMem}\ \isavar{x}\ \isavar{a}{\isacharparenright}{\kern0pt}{\isacharsemicolon}{\kern0pt}\ \isavar{ent}\ \isavar{{\isasymDelta}}\ {\isacharparenleft}{\kern0pt}\isavar{sS}\ \isavar{x}{\isacharparenright}{\kern0pt}{\isacharsemicolon}{\kern0pt}\ \isavar{ent}\ \isavar{{\isasymDelta}}\ {\isacharparenleft}{\kern0pt}\isavar{sMem}\ \isavar{y}\ {\isacharparenleft}{\kern0pt}\isaconst{gml{\isacharunderscore}{\kern0pt}pib{\isachardot}{\kern0pt}gml{\isacharunderscore}{\kern0pt}uu}\ \isavar{sUni}\ \isavar{f}{\isacharparenright}{\kern0pt}{\isacharparenright}{\kern0pt}{\isacharsemicolon}{\kern0pt}\ \isavar{ent}\ \isavar{{\isasymDelta}}\ {\isacharparenleft}{\kern0pt}\isavar{sMem}\ {\isacharparenleft}{\kern0pt}\isaconst{gml{\isacharunderscore}{\kern0pt}pib{\isachardot}{\kern0pt}gml{\isacharunderscore}{\kern0pt}kp}\ \isavar{sPair}\ \isavar{x}\ \isavar{y}{\isacharparenright}{\kern0pt}\ \isavar{f}{\isacharparenright}{\kern0pt}{\isasymrbrakk}\ {\isasymLongrightarrow}\ \isavar{ent}\ \isavar{{\isasymDelta}}\ {\isacharparenleft}{\kern0pt}\isavar{sEq}\ {\isacharparenleft}{\kern0pt}\isaconst{gml{\isacharunderscore}{\kern0pt}pib{\isachardot}{\kern0pt}gml{\isacharunderscore}{\kern0pt}app}\ \isavar{sMem}\ \isavar{sPair}\ \isavar{sUni}\ \isavar{sSep}\ \isavar{f}\ \isavar{x}{\isacharparenright}{\kern0pt}\ \isavar{y}{\isacharparenright}{\kern0pt}}%
}%
\SNIP{Hybrids-Paper-Statements:thm:gml-ballB+1-0}{%
\isakeywordONE{thm}\isamarkupfalse%
\ gml{\isacharunderscore}{\kern0pt}ballB%
\isanewline%
}%
\SNIP{Hybrids-Paper-Statements:thm:gml-ballB+1-1}{%
\isa{{\isasymlbrakk}\isaconst{gml{\isacharunderscore}{\kern0pt}pib}\ \isavar{sS}\ \isavar{sEq}\ \isavar{sMem}\ \isavar{sAll}\ \isavar{W}\ \isavar{HS}\ \isavar{ent}\ \isavar{sEmp}\ \isavar{sPair}\ \isavar{sUni}\ \isavar{sPow}\ \isavar{sSep}\ \isavar{sRep}{\isacharsemicolon}{\kern0pt}\ \isaconst{wfcW}\ \isavar{W}\ \isavar{{\isasymDelta}}{\isacharsemicolon}{\kern0pt}\ \isavar{ent}\ \isavar{{\isasymDelta}}\ {\isacharparenleft}{\kern0pt}\isavar{sS}\ \isavar{a}{\isacharparenright}{\kern0pt}{\isacharsemicolon}{\kern0pt}\ \isavar{W}\ \isavar{c}{\isacharsemicolon}{\kern0pt}\ {\isasymAnd}\isabound{{\isasymDelta}{\isacharprime}{\kern0pt}}\ \isabound{x}{\isachardot}{\kern0pt}\ {\isasymlbrakk}\isaconst{wfcW}\ \isavar{W}\ \isabound{{\isasymDelta}{\isacharprime}{\kern0pt}}{\isacharsemicolon}{\kern0pt}\ {\isasymAnd}\isabound{{\isasymphi}}{\isachardot}{\kern0pt}\ \isavar{ent}\ \isavar{{\isasymDelta}}\ \isabound{{\isasymphi}}\ {\isasymLongrightarrow}\ \isavar{ent}\ \isabound{{\isasymDelta}{\isacharprime}{\kern0pt}}\ \isabound{{\isasymphi}}{\isacharsemicolon}{\kern0pt}\ \isavar{ent}\ \isabound{{\isasymDelta}{\isacharprime}{\kern0pt}}\ {\isacharparenleft}{\kern0pt}\isavar{sS}\ \isabound{x}{\isacharparenright}{\kern0pt}{\isacharsemicolon}{\kern0pt}\ \isavar{ent}\ \isabound{{\isasymDelta}{\isacharprime}{\kern0pt}}\ {\isacharparenleft}{\kern0pt}\isavar{sMem}\ \isabound{x}\ \isavar{a}{\isacharparenright}{\kern0pt}{\isasymrbrakk}\ {\isasymLongrightarrow}\ \isavar{ent}\ \isabound{{\isasymDelta}{\isacharprime}{\kern0pt}}\ {\isacharparenleft}{\kern0pt}\isaconst{bsub}\ \isabound{x}\ \isavar{c}\ \isactrlbold B{\isacharparenright}{\kern0pt}{\isasymrbrakk}\ {\isasymLongrightarrow}\ \isavar{ent}\ \isavar{{\isasymDelta}}\ {\isacharparenleft}{\kern0pt}\isaconst{gset{\isacharunderscore}{\kern0pt}ops{\isachardot}{\kern0pt}sBall}\ \isavar{sMem}\ \isavar{sAll}\ \isavar{a}\ {\isacharparenleft}{\kern0pt}\isactrlbold {\isasymlambda}\isavar{c}{\isacharparenright}{\kern0pt}\ \isactrlbold B{\isacharparenright}{\kern0pt}}%
}%
\SNIP{Hybrids-Paper-Statements:thm:gml-ball-transfer+1-0}{%
\isakeywordONE{thm}\isamarkupfalse%
\ gml{\isacharunderscore}{\kern0pt}ball{\isacharunderscore}{\kern0pt}transfer%
\isanewline%
}%
\SNIP{Hybrids-Paper-Statements:thm:gml-ball-transfer+1-1}{%
\isa{{\isasymlbrakk}\isaconst{gml{\isacharunderscore}{\kern0pt}pib}\ \isavar{sS}\ \isavar{sEq}\ \isavar{sMem}\ \isavar{sAll}\ \isavar{W}\ \isavar{HS}\ \isavar{ent}\ \isavar{sEmp}\ \isavar{sPair}\ \isavar{sUni}\ \isavar{sPow}\ \isavar{sSep}\ \isavar{sRep}{\isacharsemicolon}{\kern0pt}\ \isaconst{wfcW}\ \isavar{W}\ \isavar{{\isasymDelta}}{\isacharsemicolon}{\kern0pt}\ \isavar{ent}\ \isavar{{\isasymDelta}}\ {\isacharparenleft}{\kern0pt}\isavar{sS}\ \isavar{a{\isacharprime}{\kern0pt}}{\isacharparenright}{\kern0pt}{\isacharsemicolon}{\kern0pt}\ \isavar{ent}\ \isavar{{\isasymDelta}}\ {\isacharparenleft}{\kern0pt}\isavar{sEq}\ \isavar{a}\ \isavar{a{\isacharprime}{\kern0pt}}{\isacharparenright}{\kern0pt}{\isacharsemicolon}{\kern0pt}\ \isavar{W}\ \isavar{c}{\isacharsemicolon}{\kern0pt}\ \isavar{ent}\ \isavar{{\isasymDelta}}\ {\isacharparenleft}{\kern0pt}\isaconst{gset{\isacharunderscore}{\kern0pt}ops{\isachardot}{\kern0pt}sBall}\ \isavar{sMem}\ \isavar{sAll}\ \isavar{a}\ {\isacharparenleft}{\kern0pt}\isactrlbold {\isasymlambda}\isavar{c}{\isacharparenright}{\kern0pt}{\isacharparenright}{\kern0pt}{\isasymrbrakk}\ {\isasymLongrightarrow}\ \isavar{ent}\ \isavar{{\isasymDelta}}\ {\isacharparenleft}{\kern0pt}\isaconst{gset{\isacharunderscore}{\kern0pt}ops{\isachardot}{\kern0pt}sBall}\ \isavar{sMem}\ \isavar{sAll}\ \isavar{a{\isacharprime}{\kern0pt}}\ {\isacharparenleft}{\kern0pt}\isactrlbold {\isasymlambda}\isavar{c}{\isacharparenright}{\kern0pt}{\isacharparenright}{\kern0pt}}%
}%
\SNIP{Hybrids-Paper-Statements:thm:gml-betaE+1-0}{%
\isakeywordONE{thm}\isamarkupfalse%
\ gml{\isacharunderscore}{\kern0pt}betaE%
\isanewline%
}%
\SNIP{Hybrids-Paper-Statements:thm:gml-betaE+1-1}{%
\isa{{\isasymlbrakk}\isaconst{gml{\isacharunderscore}{\kern0pt}pib}\ \isavar{sS}\ \isavar{sEq}\ \isavar{sMem}\ \isavar{sAll}\ \isavar{W}\ \isavar{HS}\ \isavar{ent}\ \isavar{sEmp}\ \isavar{sPair}\ \isavar{sUni}\ \isavar{sPow}\ \isavar{sSep}\ \isavar{sRep}{\isacharsemicolon}{\kern0pt}\ \isavar{W}\ \isavar{x}{\isacharsemicolon}{\kern0pt}\ \isavar{ent}\ \isavar{{\isasymDelta}}\ {\isacharparenleft}{\kern0pt}{\isacharparenleft}{\kern0pt}\isactrlbold {\isasymlambda}\isavar{c}{\isacharparenright}{\kern0pt}\ \isactrlbold {\isasymcdot}\ \isavar{x}{\isacharparenright}{\kern0pt}{\isasymrbrakk}\ {\isasymLongrightarrow}\ \isavar{ent}\ \isavar{{\isasymDelta}}\ {\isacharparenleft}{\kern0pt}\isaconst{bsub}\ \isavar{x}\ \isavar{c}{\isacharparenright}{\kern0pt}}%
}%
\SNIP{Hybrids-Paper-Statements:thm:gml-betaEq+1-0}{%
\isakeywordONE{thm}\isamarkupfalse%
\ gml{\isacharunderscore}{\kern0pt}betaEq%
\isanewline%
}%
\SNIP{Hybrids-Paper-Statements:thm:gml-betaEq+1-1}{%
\isa{{\isasymlbrakk}\isaconst{gml{\isacharunderscore}{\kern0pt}pib}\ \isavar{sS}\ \isavar{sEq}\ \isavar{sMem}\ \isavar{sAll}\ \isavar{W}\ \isavar{HS}\ \isavar{ent}\ \isavar{sEmp}\ \isavar{sPair}\ \isavar{sUni}\ \isavar{sPow}\ \isavar{sSep}\ \isavar{sRep}{\isacharsemicolon}{\kern0pt}\ \isavar{W}\ \isavar{x}{\isacharsemicolon}{\kern0pt}\ \isavar{ent}\ \isavar{{\isasymDelta}}\ {\isacharparenleft}{\kern0pt}\isavar{sS}\ {\isacharparenleft}{\kern0pt}\isaconst{bsub}\ \isavar{x}\ \isavar{c}{\isacharparenright}{\kern0pt}{\isacharparenright}{\kern0pt}{\isasymrbrakk}\ {\isasymLongrightarrow}\ \isavar{ent}\ \isavar{{\isasymDelta}}\ {\isacharparenleft}{\kern0pt}\isavar{sEq}\ {\isacharparenleft}{\kern0pt}{\isacharparenleft}{\kern0pt}\isactrlbold {\isasymlambda}\isavar{c}{\isacharparenright}{\kern0pt}\ \isactrlbold {\isasymcdot}\ \isavar{x}{\isacharparenright}{\kern0pt}\ {\isacharparenleft}{\kern0pt}\isaconst{bsub}\ \isavar{x}\ \isavar{c}{\isacharparenright}{\kern0pt}{\isacharparenright}{\kern0pt}}%
}%
\SNIP{Hybrids-Paper-Statements:thm:gml-betaI+1-0}{%
\isakeywordONE{thm}\isamarkupfalse%
\ gml{\isacharunderscore}{\kern0pt}betaI%
\isanewline%
}%
\SNIP{Hybrids-Paper-Statements:thm:gml-betaI+1-1}{%
\isa{{\isasymlbrakk}\isaconst{gml{\isacharunderscore}{\kern0pt}pib}\ \isavar{sS}\ \isavar{sEq}\ \isavar{sMem}\ \isavar{sAll}\ \isavar{W}\ \isavar{HS}\ \isavar{ent}\ \isavar{sEmp}\ \isavar{sPair}\ \isavar{sUni}\ \isavar{sPow}\ \isavar{sSep}\ \isavar{sRep}{\isacharsemicolon}{\kern0pt}\ \isavar{W}\ \isavar{x}{\isacharsemicolon}{\kern0pt}\ \isavar{ent}\ \isavar{{\isasymDelta}}\ {\isacharparenleft}{\kern0pt}\isaconst{bsub}\ \isavar{x}\ \isavar{c}{\isacharparenright}{\kern0pt}{\isasymrbrakk}\ {\isasymLongrightarrow}\ \isavar{ent}\ \isavar{{\isasymDelta}}\ {\isacharparenleft}{\kern0pt}{\isacharparenleft}{\kern0pt}\isactrlbold {\isasymlambda}\isavar{c}{\isacharparenright}{\kern0pt}\ \isactrlbold {\isasymcdot}\ \isavar{x}{\isacharparenright}{\kern0pt}}%
}%
\SNIP{Hybrids-Paper-Statements:thm:gml-beta-eq+1-0}{%
\isakeywordONE{thm}\isamarkupfalse%
\ gml{\isacharunderscore}{\kern0pt}beta{\isacharunderscore}{\kern0pt}eq%
\isanewline%
}%
\SNIP{Hybrids-Paper-Statements:thm:gml-beta-eq+1-1}{%
\isa{{\isasymlbrakk}\isaconst{gml{\isacharunderscore}{\kern0pt}pib}\ \isavar{sS}\ \isavar{sEq}\ \isavar{sMem}\ \isavar{sAll}\ \isavar{W}\ \isavar{HS}\ \isavar{ent}\ \isavar{sEmp}\ \isavar{sPair}\ \isavar{sUni}\ \isavar{sPow}\ \isavar{sSep}\ \isavar{sRep}{\isacharsemicolon}{\kern0pt}\ \isaconst{wfcW}\ \isavar{W}\ \isavar{{\isasymDelta}}{\isacharsemicolon}{\kern0pt}\ \isavar{ent}\ \isavar{{\isasymDelta}}\ {\isacharparenleft}{\kern0pt}\isavar{sS}\ \isavar{a}{\isacharparenright}{\kern0pt}{\isacharsemicolon}{\kern0pt}\ \isavar{W}\ \isavar{b}{\isacharsemicolon}{\kern0pt}\ \isavar{W}\ \isavar{t}{\isacharsemicolon}{\kern0pt}\ {\isasymAnd}\isabound{{\isasymDelta}{\isacharprime}{\kern0pt}}\ \isabound{x}{\isachardot}{\kern0pt}\ {\isasymlbrakk}\isaconst{wfcW}\ \isavar{W}\ \isabound{{\isasymDelta}{\isacharprime}{\kern0pt}}{\isacharsemicolon}{\kern0pt}\ {\isasymAnd}\isabound{{\isasymphi}}{\isachardot}{\kern0pt}\ \isavar{ent}\ \isavar{{\isasymDelta}}\ \isabound{{\isasymphi}}\ {\isasymLongrightarrow}\ \isavar{ent}\ \isabound{{\isasymDelta}{\isacharprime}{\kern0pt}}\ \isabound{{\isasymphi}}{\isacharsemicolon}{\kern0pt}\ \isavar{ent}\ \isabound{{\isasymDelta}{\isacharprime}{\kern0pt}}\ {\isacharparenleft}{\kern0pt}\isavar{sS}\ \isabound{x}{\isacharparenright}{\kern0pt}{\isacharsemicolon}{\kern0pt}\ \isavar{ent}\ \isabound{{\isasymDelta}{\isacharprime}{\kern0pt}}\ {\isacharparenleft}{\kern0pt}\isavar{sMem}\ \isabound{x}\ \isavar{a}{\isacharparenright}{\kern0pt}{\isasymrbrakk}\ {\isasymLongrightarrow}\ \isavar{ent}\ \isabound{{\isasymDelta}{\isacharprime}{\kern0pt}}\ {\isacharparenleft}{\kern0pt}\isavar{sS}\ {\isacharparenleft}{\kern0pt}\isaconst{bsub}\ \isabound{x}\ \isavar{b}{\isacharparenright}{\kern0pt}{\isacharparenright}{\kern0pt}{\isacharsemicolon}{\kern0pt}\ {\isasymAnd}\isabound{{\isasymDelta}{\isacharprime}{\kern0pt}}\ \isabound{x}{\isachardot}{\kern0pt}\ {\isasymlbrakk}\isaconst{wfcW}\ \isavar{W}\ \isabound{{\isasymDelta}{\isacharprime}{\kern0pt}}{\isacharsemicolon}{\kern0pt}\ {\isasymAnd}\isabound{{\isasymphi}}{\isachardot}{\kern0pt}\ \isavar{ent}\ \isavar{{\isasymDelta}}\ \isabound{{\isasymphi}}\ {\isasymLongrightarrow}\ \isavar{ent}\ \isabound{{\isasymDelta}{\isacharprime}{\kern0pt}}\ \isabound{{\isasymphi}}{\isacharsemicolon}{\kern0pt}\ \isavar{ent}\ \isabound{{\isasymDelta}{\isacharprime}{\kern0pt}}\ {\isacharparenleft}{\kern0pt}\isavar{sS}\ \isabound{x}{\isacharparenright}{\kern0pt}{\isacharsemicolon}{\kern0pt}\ \isavar{ent}\ \isabound{{\isasymDelta}{\isacharprime}{\kern0pt}}\ {\isacharparenleft}{\kern0pt}\isavar{sMem}\ \isabound{x}\ \isavar{a}{\isacharparenright}{\kern0pt}{\isasymrbrakk}\ {\isasymLongrightarrow}\ \isavar{ent}\ \isabound{{\isasymDelta}{\isacharprime}{\kern0pt}}\ {\isacharparenleft}{\kern0pt}\isavar{sMem}\ {\isacharparenleft}{\kern0pt}\isaconst{bsub}\ \isabound{x}\ \isavar{t}{\isacharparenright}{\kern0pt}\ {\isacharparenleft}{\kern0pt}\isaconst{bsub}\ \isabound{x}\ \isavar{b}{\isacharparenright}{\kern0pt}{\isacharparenright}{\kern0pt}{\isacharsemicolon}{\kern0pt}\ \isavar{ent}\ \isavar{{\isasymDelta}}\ {\isacharparenleft}{\kern0pt}\isavar{sS}\ \isavar{x}{\isacharparenright}{\kern0pt}{\isacharsemicolon}{\kern0pt}\ \isavar{ent}\ \isavar{{\isasymDelta}}\ {\isacharparenleft}{\kern0pt}\isavar{sMem}\ \isavar{x}\ \isavar{a}{\isacharparenright}{\kern0pt}{\isasymrbrakk}\ {\isasymLongrightarrow}\ \isavar{ent}\ \isavar{{\isasymDelta}}\ {\isacharparenleft}{\kern0pt}\isavar{sEq}\ {\isacharparenleft}{\kern0pt}\isaconst{gml{\isacharunderscore}{\kern0pt}pib{\isachardot}{\kern0pt}gml{\isacharunderscore}{\kern0pt}app}\ \isavar{sMem}\ \isavar{sPair}\ \isavar{sUni}\ \isavar{sSep}\ {\isacharparenleft}{\kern0pt}\isaconst{gml{\isacharunderscore}{\kern0pt}pib{\isachardot}{\kern0pt}gml{\isacharunderscore}{\kern0pt}lam}\ \isavar{sPair}\ \isavar{sRep}\ \isavar{a}\ \isavar{t}{\isacharparenright}{\kern0pt}\ \isavar{x}{\isacharparenright}{\kern0pt}\ {\isacharparenleft}{\kern0pt}\isaconst{bsub}\ \isavar{x}\ \isavar{t}{\isacharparenright}{\kern0pt}{\isacharparenright}{\kern0pt}}%
}%
\SNIP{Hybrids-Paper-Statements:thm:gml-bexB+1-0}{%
\isakeywordONE{thm}\isamarkupfalse%
\ gml{\isacharunderscore}{\kern0pt}bexB%
\isanewline%
}%
\SNIP{Hybrids-Paper-Statements:thm:gml-bexB+1-1}{%
\isa{{\isasymlbrakk}\isaconst{gml{\isacharunderscore}{\kern0pt}pib}\ \isavar{sS}\ \isavar{sEq}\ \isavar{sMem}\ \isavar{sAll}\ \isavar{W}\ \isavar{HS}\ \isavar{ent}\ \isavar{sEmp}\ \isavar{sPair}\ \isavar{sUni}\ \isavar{sPow}\ \isavar{sSep}\ \isavar{sRep}{\isacharsemicolon}{\kern0pt}\ \isaconst{wfcW}\ \isavar{W}\ \isavar{{\isasymDelta}}{\isacharsemicolon}{\kern0pt}\ \isavar{ent}\ \isavar{{\isasymDelta}}\ {\isacharparenleft}{\kern0pt}\isavar{sS}\ \isavar{a}{\isacharparenright}{\kern0pt}{\isacharsemicolon}{\kern0pt}\ \isavar{W}\ \isavar{c}{\isacharsemicolon}{\kern0pt}\ {\isasymAnd}\isabound{{\isasymDelta}{\isacharprime}{\kern0pt}}\ \isabound{x}{\isachardot}{\kern0pt}\ {\isasymlbrakk}\isaconst{wfcW}\ \isavar{W}\ \isabound{{\isasymDelta}{\isacharprime}{\kern0pt}}{\isacharsemicolon}{\kern0pt}\ {\isasymAnd}\isabound{{\isasymphi}}{\isachardot}{\kern0pt}\ \isavar{ent}\ \isavar{{\isasymDelta}}\ \isabound{{\isasymphi}}\ {\isasymLongrightarrow}\ \isavar{ent}\ \isabound{{\isasymDelta}{\isacharprime}{\kern0pt}}\ \isabound{{\isasymphi}}{\isacharsemicolon}{\kern0pt}\ \isavar{ent}\ \isabound{{\isasymDelta}{\isacharprime}{\kern0pt}}\ {\isacharparenleft}{\kern0pt}\isavar{sS}\ \isabound{x}{\isacharparenright}{\kern0pt}{\isacharsemicolon}{\kern0pt}\ \isavar{ent}\ \isabound{{\isasymDelta}{\isacharprime}{\kern0pt}}\ {\isacharparenleft}{\kern0pt}\isavar{sMem}\ \isabound{x}\ \isavar{a}{\isacharparenright}{\kern0pt}{\isasymrbrakk}\ {\isasymLongrightarrow}\ \isavar{ent}\ \isabound{{\isasymDelta}{\isacharprime}{\kern0pt}}\ {\isacharparenleft}{\kern0pt}\isaconst{bsub}\ \isabound{x}\ \isavar{c}\ \isactrlbold B{\isacharparenright}{\kern0pt}{\isasymrbrakk}\ {\isasymLongrightarrow}\ \isavar{ent}\ \isavar{{\isasymDelta}}\ {\isacharparenleft}{\kern0pt}\isaconst{gset{\isacharunderscore}{\kern0pt}ops{\isachardot}{\kern0pt}sBex}\ \isavar{sMem}\ \isavar{sAll}\ \isavar{a}\ {\isacharparenleft}{\kern0pt}\isactrlbold {\isasymlambda}\isavar{c}{\isacharparenright}{\kern0pt}\ \isactrlbold B{\isacharparenright}{\kern0pt}}%
}%
\SNIP{Hybrids-Paper-Statements:thm:gml-bexE+1-0}{%
\isakeywordONE{thm}\isamarkupfalse%
\ gml{\isacharunderscore}{\kern0pt}bexE%
\isanewline%
}%
\SNIP{Hybrids-Paper-Statements:thm:gml-bexE+1-1}{%
\isa{{\isasymlbrakk}\isaconst{gml{\isacharunderscore}{\kern0pt}pib}\ \isavar{sS}\ \isavar{sEq}\ \isavar{sMem}\ \isavar{sAll}\ \isavar{W}\ \isavar{HS}\ \isavar{ent}\ \isavar{sEmp}\ \isavar{sPair}\ \isavar{sUni}\ \isavar{sPow}\ \isavar{sSep}\ \isavar{sRep}{\isacharsemicolon}{\kern0pt}\ \isaconst{wfcW}\ \isavar{W}\ \isavar{{\isasymDelta}}{\isacharsemicolon}{\kern0pt}\ \isavar{ent}\ \isavar{{\isasymDelta}}\ {\isacharparenleft}{\kern0pt}\isaconst{gset{\isacharunderscore}{\kern0pt}ops{\isachardot}{\kern0pt}sBex}\ \isavar{sMem}\ \isavar{sAll}\ \isavar{a}\ {\isacharparenleft}{\kern0pt}\isactrlbold {\isasymlambda}\isavar{c}{\isacharparenright}{\kern0pt}{\isacharparenright}{\kern0pt}{\isacharsemicolon}{\kern0pt}\ {\isasymAnd}\isabound{{\isasymDelta}{\isacharprime}{\kern0pt}}\ \isabound{x}{\isachardot}{\kern0pt}\ {\isasymlbrakk}\isaconst{wfcW}\ \isavar{W}\ \isabound{{\isasymDelta}{\isacharprime}{\kern0pt}}{\isacharsemicolon}{\kern0pt}\ {\isasymAnd}\isabound{{\isasymphi}}{\isachardot}{\kern0pt}\ \isavar{ent}\ \isavar{{\isasymDelta}}\ \isabound{{\isasymphi}}\ {\isasymLongrightarrow}\ \isavar{ent}\ \isabound{{\isasymDelta}{\isacharprime}{\kern0pt}}\ \isabound{{\isasymphi}}{\isacharsemicolon}{\kern0pt}\ \isavar{ent}\ \isabound{{\isasymDelta}{\isacharprime}{\kern0pt}}\ {\isacharparenleft}{\kern0pt}\isavar{sS}\ \isabound{x}{\isacharparenright}{\kern0pt}{\isacharsemicolon}{\kern0pt}\ \isavar{ent}\ \isabound{{\isasymDelta}{\isacharprime}{\kern0pt}}\ {\isacharparenleft}{\kern0pt}\isavar{sMem}\ \isabound{x}\ \isavar{a}{\isacharparenright}{\kern0pt}{\isacharsemicolon}{\kern0pt}\ \isavar{ent}\ \isabound{{\isasymDelta}{\isacharprime}{\kern0pt}}\ {\isacharparenleft}{\kern0pt}\isaconst{bsub}\ \isabound{x}\ \isavar{c}{\isacharparenright}{\kern0pt}{\isasymrbrakk}\ {\isasymLongrightarrow}\ \isavar{ent}\ \isabound{{\isasymDelta}{\isacharprime}{\kern0pt}}\ \isavar{G}{\isasymrbrakk}\ {\isasymLongrightarrow}\ \isavar{ent}\ \isavar{{\isasymDelta}}\ \isavar{G}}%
}%
\SNIP{Hybrids-Paper-Statements:thm:gml-c-kp+1-0}{%
\isakeywordONE{thm}\isamarkupfalse%
\ gml{\isacharunderscore}{\kern0pt}c{\isacharunderscore}{\kern0pt}kp%
\isanewline%
}%
\SNIP{Hybrids-Paper-Statements:thm:gml-c-kp+1-1}{%
\isa{{\isasymlbrakk}\isaconst{gml{\isacharunderscore}{\kern0pt}pib}\ \isavar{sS}\ \isavar{sEq}\ \isavar{sMem}\ \isavar{sAll}\ \isavar{W}\ \isavar{HS}\ \isavar{ent}\ \isavar{sEmp}\ \isavar{sPair}\ \isavar{sUni}\ \isavar{sPow}\ \isavar{sSep}\ \isavar{sRep}{\isacharsemicolon}{\kern0pt}\ \isaconst{wfcW}\ \isavar{W}\ \isavar{{\isasymDelta}{\isacharprime}{\kern0pt}}{\isacharsemicolon}{\kern0pt}\ \isavar{ent}\ \isavar{{\isasymDelta}{\isacharprime}{\kern0pt}}\ {\isacharparenleft}{\kern0pt}\isavar{sS}\ \isavar{u}{\isacharparenright}{\kern0pt}{\isacharsemicolon}{\kern0pt}\ \isavar{ent}\ \isavar{{\isasymDelta}{\isacharprime}{\kern0pt}}\ {\isacharparenleft}{\kern0pt}\isaconst{gset{\isacharunderscore}{\kern0pt}ops{\isachardot}{\kern0pt}gml{\isacharunderscore}{\kern0pt}Univ}\ \isavar{sEq}\ \isavar{sMem}\ \isavar{sAll}\ \isavar{u}{\isacharparenright}{\kern0pt}{\isacharsemicolon}{\kern0pt}\ \isavar{ent}\ \isavar{{\isasymDelta}{\isacharprime}{\kern0pt}}\ {\isacharparenleft}{\kern0pt}\isavar{sMem}\ \isavar{x}\ \isavar{u}{\isacharparenright}{\kern0pt}{\isacharsemicolon}{\kern0pt}\ \isavar{ent}\ \isavar{{\isasymDelta}{\isacharprime}{\kern0pt}}\ {\isacharparenleft}{\kern0pt}\isavar{sMem}\ \isavar{y}\ \isavar{u}{\isacharparenright}{\kern0pt}{\isasymrbrakk}\ {\isasymLongrightarrow}\ \isavar{ent}\ \isavar{{\isasymDelta}{\isacharprime}{\kern0pt}}\ {\isacharparenleft}{\kern0pt}\isavar{sMem}\ {\isacharparenleft}{\kern0pt}\isaconst{gml{\isacharunderscore}{\kern0pt}pib{\isachardot}{\kern0pt}gml{\isacharunderscore}{\kern0pt}kp}\ \isavar{sPair}\ \isavar{x}\ \isavar{y}{\isacharparenright}{\kern0pt}\ \isavar{u}{\isacharparenright}{\kern0pt}}%
}%
\SNIP{Hybrids-Paper-Statements:thm:gml-c-pair+1-0}{%
\isakeywordONE{thm}\isamarkupfalse%
\ gml{\isacharunderscore}{\kern0pt}c{\isacharunderscore}{\kern0pt}pair%
\isanewline%
}%
\SNIP{Hybrids-Paper-Statements:thm:gml-c-pair+1-1}{%
\isa{{\isasymlbrakk}\isaconst{gml{\isacharunderscore}{\kern0pt}pib}\ \isavar{sS}\ \isavar{sEq}\ \isavar{sMem}\ \isavar{sAll}\ \isavar{W}\ \isavar{HS}\ \isavar{ent}\ \isavar{sEmp}\ \isavar{sPair}\ \isavar{sUni}\ \isavar{sPow}\ \isavar{sSep}\ \isavar{sRep}{\isacharsemicolon}{\kern0pt}\ \isaconst{wfcW}\ \isavar{W}\ \isavar{{\isasymDelta}{\isacharprime}{\kern0pt}}{\isacharsemicolon}{\kern0pt}\ \isavar{ent}\ \isavar{{\isasymDelta}{\isacharprime}{\kern0pt}}\ {\isacharparenleft}{\kern0pt}\isavar{sS}\ \isavar{u}{\isacharparenright}{\kern0pt}{\isacharsemicolon}{\kern0pt}\ \isavar{ent}\ \isavar{{\isasymDelta}{\isacharprime}{\kern0pt}}\ {\isacharparenleft}{\kern0pt}\isaconst{gset{\isacharunderscore}{\kern0pt}ops{\isachardot}{\kern0pt}gml{\isacharunderscore}{\kern0pt}Univ}\ \isavar{sEq}\ \isavar{sMem}\ \isavar{sAll}\ \isavar{u}{\isacharparenright}{\kern0pt}{\isacharsemicolon}{\kern0pt}\ \isavar{ent}\ \isavar{{\isasymDelta}{\isacharprime}{\kern0pt}}\ {\isacharparenleft}{\kern0pt}\isavar{sMem}\ \isavar{x}\ \isavar{u}{\isacharparenright}{\kern0pt}{\isacharsemicolon}{\kern0pt}\ \isavar{ent}\ \isavar{{\isasymDelta}{\isacharprime}{\kern0pt}}\ {\isacharparenleft}{\kern0pt}\isavar{sMem}\ \isavar{y}\ \isavar{u}{\isacharparenright}{\kern0pt}{\isasymrbrakk}\ {\isasymLongrightarrow}\ \isavar{ent}\ \isavar{{\isasymDelta}{\isacharprime}{\kern0pt}}\ {\isacharparenleft}{\kern0pt}\isavar{sMem}\ {\isacharparenleft}{\kern0pt}\isavar{sPair}\ \isavar{x}\ \isavar{y}{\isacharparenright}{\kern0pt}\ \isavar{u}{\isacharparenright}{\kern0pt}}%
}%
\SNIP{Hybrids-Paper-Statements:thm:gml-c-pow+1-0}{%
\isakeywordONE{thm}\isamarkupfalse%
\ gml{\isacharunderscore}{\kern0pt}c{\isacharunderscore}{\kern0pt}pow%
\isanewline%
}%
\SNIP{Hybrids-Paper-Statements:thm:gml-c-pow+1-1}{%
\isa{{\isasymlbrakk}\isaconst{gml{\isacharunderscore}{\kern0pt}pib}\ \isavar{sS}\ \isavar{sEq}\ \isavar{sMem}\ \isavar{sAll}\ \isavar{W}\ \isavar{HS}\ \isavar{ent}\ \isavar{sEmp}\ \isavar{sPair}\ \isavar{sUni}\ \isavar{sPow}\ \isavar{sSep}\ \isavar{sRep}{\isacharsemicolon}{\kern0pt}\ \isaconst{wfcW}\ \isavar{W}\ \isavar{{\isasymDelta}{\isacharprime}{\kern0pt}}{\isacharsemicolon}{\kern0pt}\ \isavar{ent}\ \isavar{{\isasymDelta}{\isacharprime}{\kern0pt}}\ {\isacharparenleft}{\kern0pt}\isavar{sS}\ \isavar{u}{\isacharparenright}{\kern0pt}{\isacharsemicolon}{\kern0pt}\ \isavar{ent}\ \isavar{{\isasymDelta}{\isacharprime}{\kern0pt}}\ {\isacharparenleft}{\kern0pt}\isaconst{gset{\isacharunderscore}{\kern0pt}ops{\isachardot}{\kern0pt}gml{\isacharunderscore}{\kern0pt}Univ}\ \isavar{sEq}\ \isavar{sMem}\ \isavar{sAll}\ \isavar{u}{\isacharparenright}{\kern0pt}{\isacharsemicolon}{\kern0pt}\ \isavar{ent}\ \isavar{{\isasymDelta}{\isacharprime}{\kern0pt}}\ {\isacharparenleft}{\kern0pt}\isavar{sMem}\ \isavar{x}\ \isavar{u}{\isacharparenright}{\kern0pt}{\isasymrbrakk}\ {\isasymLongrightarrow}\ \isavar{ent}\ \isavar{{\isasymDelta}{\isacharprime}{\kern0pt}}\ {\isacharparenleft}{\kern0pt}\isavar{sMem}\ {\isacharparenleft}{\kern0pt}\isavar{sPow}\ \isavar{x}{\isacharparenright}{\kern0pt}\ \isavar{u}{\isacharparenright}{\kern0pt}}%
}%
\SNIP{Hybrids-Paper-Statements:thm:gml-c-tr+1-0}{%
\isakeywordONE{thm}\isamarkupfalse%
\ gml{\isacharunderscore}{\kern0pt}c{\isacharunderscore}{\kern0pt}tr%
\isanewline%
}%
\SNIP{Hybrids-Paper-Statements:thm:gml-c-tr+1-1}{%
\isa{{\isasymlbrakk}\isaconst{gml{\isacharunderscore}{\kern0pt}pib}\ \isavar{sS}\ \isavar{sEq}\ \isavar{sMem}\ \isavar{sAll}\ \isavar{W}\ \isavar{HS}\ \isavar{ent}\ \isavar{sEmp}\ \isavar{sPair}\ \isavar{sUni}\ \isavar{sPow}\ \isavar{sSep}\ \isavar{sRep}{\isacharsemicolon}{\kern0pt}\ \isavar{ent}\ \isavar{{\isasymDelta}{\isacharprime}{\kern0pt}}\ {\isacharparenleft}{\kern0pt}\isavar{sS}\ \isavar{u}{\isacharparenright}{\kern0pt}{\isacharsemicolon}{\kern0pt}\ \isavar{ent}\ \isavar{{\isasymDelta}{\isacharprime}{\kern0pt}}\ {\isacharparenleft}{\kern0pt}\isaconst{gset{\isacharunderscore}{\kern0pt}ops{\isachardot}{\kern0pt}gml{\isacharunderscore}{\kern0pt}Univ}\ \isavar{sEq}\ \isavar{sMem}\ \isavar{sAll}\ \isavar{u}{\isacharparenright}{\kern0pt}{\isacharsemicolon}{\kern0pt}\ \isavar{ent}\ \isavar{{\isasymDelta}{\isacharprime}{\kern0pt}}\ {\isacharparenleft}{\kern0pt}\isavar{sMem}\ \isavar{y}\ \isavar{u}{\isacharparenright}{\kern0pt}{\isacharsemicolon}{\kern0pt}\ \isavar{ent}\ \isavar{{\isasymDelta}{\isacharprime}{\kern0pt}}\ {\isacharparenleft}{\kern0pt}\isavar{sMem}\ \isavar{z}\ \isavar{y}{\isacharparenright}{\kern0pt}{\isasymrbrakk}\ {\isasymLongrightarrow}\ \isavar{ent}\ \isavar{{\isasymDelta}{\isacharprime}{\kern0pt}}\ {\isacharparenleft}{\kern0pt}\isavar{sMem}\ \isavar{z}\ \isavar{u}{\isacharparenright}{\kern0pt}}%
}%
\SNIP{Hybrids-Paper-Statements:thm:gml-c-uni+1-0}{%
\isakeywordONE{thm}\isamarkupfalse%
\ gml{\isacharunderscore}{\kern0pt}c{\isacharunderscore}{\kern0pt}uni%
\isanewline%
}%
\SNIP{Hybrids-Paper-Statements:thm:gml-c-uni+1-1}{%
\isa{{\isasymlbrakk}\isaconst{gml{\isacharunderscore}{\kern0pt}pib}\ \isavar{sS}\ \isavar{sEq}\ \isavar{sMem}\ \isavar{sAll}\ \isavar{W}\ \isavar{HS}\ \isavar{ent}\ \isavar{sEmp}\ \isavar{sPair}\ \isavar{sUni}\ \isavar{sPow}\ \isavar{sSep}\ \isavar{sRep}{\isacharsemicolon}{\kern0pt}\ \isaconst{wfcW}\ \isavar{W}\ \isavar{{\isasymDelta}{\isacharprime}{\kern0pt}}{\isacharsemicolon}{\kern0pt}\ \isavar{ent}\ \isavar{{\isasymDelta}{\isacharprime}{\kern0pt}}\ {\isacharparenleft}{\kern0pt}\isavar{sS}\ \isavar{u}{\isacharparenright}{\kern0pt}{\isacharsemicolon}{\kern0pt}\ \isavar{ent}\ \isavar{{\isasymDelta}{\isacharprime}{\kern0pt}}\ {\isacharparenleft}{\kern0pt}\isaconst{gset{\isacharunderscore}{\kern0pt}ops{\isachardot}{\kern0pt}gml{\isacharunderscore}{\kern0pt}Univ}\ \isavar{sEq}\ \isavar{sMem}\ \isavar{sAll}\ \isavar{u}{\isacharparenright}{\kern0pt}{\isacharsemicolon}{\kern0pt}\ \isavar{ent}\ \isavar{{\isasymDelta}{\isacharprime}{\kern0pt}}\ {\isacharparenleft}{\kern0pt}\isavar{sMem}\ \isavar{x}\ \isavar{u}{\isacharparenright}{\kern0pt}{\isasymrbrakk}\ {\isasymLongrightarrow}\ \isavar{ent}\ \isavar{{\isasymDelta}{\isacharprime}{\kern0pt}}\ {\isacharparenleft}{\kern0pt}\isavar{sMem}\ {\isacharparenleft}{\kern0pt}\isavar{sUni}\ \isavar{x}{\isacharparenright}{\kern0pt}\ \isavar{u}{\isacharparenright}{\kern0pt}}%
}%
\SNIP{Hybrids-Paper-Statements:thm:gml-c-vn+1-0}{%
\isakeywordONE{thm}\isamarkupfalse%
\ gml{\isacharunderscore}{\kern0pt}c{\isacharunderscore}{\kern0pt}vn%
\isanewline%
}%
\SNIP{Hybrids-Paper-Statements:thm:gml-c-vn+1-1}{%
\isa{{\isasymlbrakk}\isaconst{gml{\isacharunderscore}{\kern0pt}pib}\ \isavar{sS}\ \isavar{sEq}\ \isavar{sMem}\ \isavar{sAll}\ \isavar{W}\ \isavar{HS}\ \isavar{ent}\ \isavar{sEmp}\ \isavar{sPair}\ \isavar{sUni}\ \isavar{sPow}\ \isavar{sSep}\ \isavar{sRep}{\isacharsemicolon}{\kern0pt}\ \isaconst{wfcW}\ \isavar{W}\ \isavar{{\isasymDelta}}{\isacharsemicolon}{\kern0pt}\ \isavar{ent}\ \isavar{{\isasymDelta}}\ {\isacharparenleft}{\kern0pt}\isavar{sS}\ \isavar{u}{\isacharparenright}{\kern0pt}{\isacharsemicolon}{\kern0pt}\ \isavar{ent}\ \isavar{{\isasymDelta}}\ {\isacharparenleft}{\kern0pt}\isaconst{gset{\isacharunderscore}{\kern0pt}ops{\isachardot}{\kern0pt}gml{\isacharunderscore}{\kern0pt}UnivF}\ \isavar{sEq}\ \isavar{sMem}\ \isavar{sAll}\ \isavar{u}{\isacharparenright}{\kern0pt}{\isasymrbrakk}\ {\isasymLongrightarrow}\ \isavar{ent}\ \isavar{{\isasymDelta}}\ {\isacharparenleft}{\kern0pt}\isavar{sMem}\ {\isacharparenleft}{\kern0pt}\isaconst{gml{\isacharunderscore}{\kern0pt}pib{\isachardot}{\kern0pt}gml{\isacharunderscore}{\kern0pt}vn}\ \isavar{sEmp}\ \isavar{sPair}\ \isavar{sUni}\ \isavar{k}{\isacharparenright}{\kern0pt}\ \isavar{u}{\isacharparenright}{\kern0pt}}%
}%
\SNIP{Hybrids-Paper-Statements:thm:gml-emp-absurd+1-0}{%
\isakeywordONE{thm}\isamarkupfalse%
\ gml{\isacharunderscore}{\kern0pt}emp{\isacharunderscore}{\kern0pt}absurd%
\isanewline%
}%
\SNIP{Hybrids-Paper-Statements:thm:gml-emp-absurd+1-1}{%
\isa{{\isasymlbrakk}\isaconst{gml{\isacharunderscore}{\kern0pt}pib}\ \isavar{sS}\ \isavar{sEq}\ \isavar{sMem}\ \isavar{sAll}\ \isavar{W}\ \isavar{HS}\ \isavar{ent}\ \isavar{sEmp}\ \isavar{sPair}\ \isavar{sUni}\ \isavar{sPow}\ \isavar{sSep}\ \isavar{sRep}{\isacharsemicolon}{\kern0pt}\ \isavar{ent}\ \isavar{{\isasymDelta}}\ {\isacharparenleft}{\kern0pt}\isavar{sMem}\ \isavar{x}\ \isavar{sEmp}{\isacharparenright}{\kern0pt}{\isacharsemicolon}{\kern0pt}\ \isavar{ent}\ \isavar{{\isasymDelta}}\ {\isacharparenleft}{\kern0pt}\isavar{sS}\ \isavar{x}{\isacharparenright}{\kern0pt}{\isacharsemicolon}{\kern0pt}\ \isavar{W}\ \isavar{G}{\isasymrbrakk}\ {\isasymLongrightarrow}\ \isavar{ent}\ \isavar{{\isasymDelta}}\ \isavar{G}}%
}%
\SNIP{Hybrids-Paper-Statements:thm:gml-eta+1-0}{%
\isakeywordONE{thm}\isamarkupfalse%
\ gml{\isacharunderscore}{\kern0pt}eta%
\isanewline%
}%
\SNIP{Hybrids-Paper-Statements:thm:gml-eta+1-1}{%
\isa{{\isasymlbrakk}\isaconst{gml{\isacharunderscore}{\kern0pt}pib}\ \isavar{sS}\ \isavar{sEq}\ \isavar{sMem}\ \isavar{sAll}\ \isavar{W}\ \isavar{HS}\ \isavar{ent}\ \isavar{sEmp}\ \isavar{sPair}\ \isavar{sUni}\ \isavar{sPow}\ \isavar{sSep}\ \isavar{sRep}{\isacharsemicolon}{\kern0pt}\ \isaconst{wfcW}\ \isavar{W}\ \isavar{{\isasymDelta}}{\isacharsemicolon}{\kern0pt}\ \isavar{ent}\ \isavar{{\isasymDelta}}\ {\isacharparenleft}{\kern0pt}\isavar{sS}\ \isavar{a}{\isacharparenright}{\kern0pt}{\isacharsemicolon}{\kern0pt}\ \isavar{W}\ \isavar{b}{\isacharsemicolon}{\kern0pt}\ {\isasymAnd}\isabound{{\isasymDelta}{\isacharprime}{\kern0pt}}\ \isabound{x}{\isachardot}{\kern0pt}\ {\isasymlbrakk}\isaconst{wfcW}\ \isavar{W}\ \isabound{{\isasymDelta}{\isacharprime}{\kern0pt}}{\isacharsemicolon}{\kern0pt}\ {\isasymAnd}\isabound{{\isasymphi}}{\isachardot}{\kern0pt}\ \isavar{ent}\ \isavar{{\isasymDelta}}\ \isabound{{\isasymphi}}\ {\isasymLongrightarrow}\ \isavar{ent}\ \isabound{{\isasymDelta}{\isacharprime}{\kern0pt}}\ \isabound{{\isasymphi}}{\isacharsemicolon}{\kern0pt}\ \isavar{ent}\ \isabound{{\isasymDelta}{\isacharprime}{\kern0pt}}\ {\isacharparenleft}{\kern0pt}\isavar{sS}\ \isabound{x}{\isacharparenright}{\kern0pt}{\isacharsemicolon}{\kern0pt}\ \isavar{ent}\ \isabound{{\isasymDelta}{\isacharprime}{\kern0pt}}\ {\isacharparenleft}{\kern0pt}\isavar{sMem}\ \isabound{x}\ \isavar{a}{\isacharparenright}{\kern0pt}{\isasymrbrakk}\ {\isasymLongrightarrow}\ \isavar{ent}\ \isabound{{\isasymDelta}{\isacharprime}{\kern0pt}}\ {\isacharparenleft}{\kern0pt}\isavar{sS}\ {\isacharparenleft}{\kern0pt}\isaconst{bsub}\ \isabound{x}\ \isavar{b}{\isacharparenright}{\kern0pt}{\isacharparenright}{\kern0pt}{\isacharsemicolon}{\kern0pt}\ \isavar{ent}\ \isavar{{\isasymDelta}}\ {\isacharparenleft}{\kern0pt}\isavar{sMem}\ \isavar{f}\ {\isacharparenleft}{\kern0pt}\isaconst{gml{\isacharunderscore}{\kern0pt}pib{\isachardot}{\kern0pt}gml{\isacharunderscore}{\kern0pt}pi}\ \isavar{sEq}\ \isavar{sMem}\ \isavar{sAll}\ \isavar{sPair}\ \isavar{sUni}\ \isavar{sPow}\ \isavar{sSep}\ \isavar{sRep}\ \isavar{a}\ \isavar{b}{\isacharparenright}{\kern0pt}{\isacharparenright}{\kern0pt}{\isasymrbrakk}\ {\isasymLongrightarrow}\ \isavar{ent}\ \isavar{{\isasymDelta}}\ {\isacharparenleft}{\kern0pt}\isavar{sEq}\ {\isacharparenleft}{\kern0pt}\isaconst{gml{\isacharunderscore}{\kern0pt}pib{\isachardot}{\kern0pt}gml{\isacharunderscore}{\kern0pt}lam}\ \isavar{sPair}\ \isavar{sRep}\ \isavar{a}\ {\isacharparenleft}{\kern0pt}\isaconst{gml{\isacharunderscore}{\kern0pt}pib{\isachardot}{\kern0pt}gml{\isacharunderscore}{\kern0pt}app}\ \isavar{sMem}\ \isavar{sPair}\ \isavar{sUni}\ \isavar{sSep}\ {\isacharparenleft}{\kern0pt}\isaconst{lift}\ {\isadigit{0}}\ {\isacharparenleft}{\kern0pt}\isaconst{Suc}\ {\isadigit{0}}{\isacharparenright}{\kern0pt}\ \isavar{f}{\isacharparenright}{\kern0pt}\ \isactrlbold v\isactrlsub {\isadigit{0}}{\isacharparenright}{\kern0pt}{\isacharparenright}{\kern0pt}\ \isavar{f}{\isacharparenright}{\kern0pt}}%
}%
\SNIP{Hybrids-Paper-Statements:thm:gml-exE+1-0}{%
\isakeywordONE{thm}\isamarkupfalse%
\ gml{\isacharunderscore}{\kern0pt}exE%
\isanewline%
}%
\SNIP{Hybrids-Paper-Statements:thm:gml-exE+1-1}{%
\isa{{\isasymlbrakk}\isaconst{gml{\isacharunderscore}{\kern0pt}pib}\ \isavar{sS}\ \isavar{sEq}\ \isavar{sMem}\ \isavar{sAll}\ \isavar{W}\ \isavar{HS}\ \isavar{ent}\ \isavar{sEmp}\ \isavar{sPair}\ \isavar{sUni}\ \isavar{sPow}\ \isavar{sSep}\ \isavar{sRep}{\isacharsemicolon}{\kern0pt}\ \isaconst{wfcW}\ \isavar{W}\ \isavar{{\isasymDelta}}{\isacharsemicolon}{\kern0pt}\ \isavar{ent}\ \isavar{{\isasymDelta}}\ {\isacharparenleft}{\kern0pt}\isactrlbold {\isasymnot}\isavar{sAll}\ {\isacharparenleft}{\kern0pt}\isactrlbold {\isasymlambda}{\isacharparenleft}{\kern0pt}\isactrlbold {\isasymnot}\isavar{c}{\isacharparenright}{\kern0pt}{\isacharparenright}{\kern0pt}{\isacharparenright}{\kern0pt}{\isacharsemicolon}{\kern0pt}\ {\isasymAnd}\isabound{{\isasymDelta}{\isacharprime}{\kern0pt}}\ \isabound{v}{\isachardot}{\kern0pt}\ {\isasymlbrakk}\isaconst{wfcW}\ \isavar{W}\ \isabound{{\isasymDelta}{\isacharprime}{\kern0pt}}{\isacharsemicolon}{\kern0pt}\ {\isasymAnd}\isabound{{\isasymphi}}{\isachardot}{\kern0pt}\ \isavar{ent}\ \isavar{{\isasymDelta}}\ \isabound{{\isasymphi}}\ {\isasymLongrightarrow}\ \isavar{ent}\ \isabound{{\isasymDelta}{\isacharprime}{\kern0pt}}\ \isabound{{\isasymphi}}{\isacharsemicolon}{\kern0pt}\ \isavar{ent}\ \isabound{{\isasymDelta}{\isacharprime}{\kern0pt}}\ {\isacharparenleft}{\kern0pt}\isavar{sS}\ \isabound{v}{\isacharparenright}{\kern0pt}{\isacharsemicolon}{\kern0pt}\ \isavar{ent}\ \isabound{{\isasymDelta}{\isacharprime}{\kern0pt}}\ {\isacharparenleft}{\kern0pt}\isaconst{bsub}\ \isabound{v}\ \isavar{c}{\isacharparenright}{\kern0pt}{\isasymrbrakk}\ {\isasymLongrightarrow}\ \isavar{ent}\ \isabound{{\isasymDelta}{\isacharprime}{\kern0pt}}\ \isavar{G}{\isasymrbrakk}\ {\isasymLongrightarrow}\ \isavar{ent}\ \isavar{{\isasymDelta}}\ \isavar{G}}%
}%
\SNIP{Hybrids-Paper-Statements:thm:gml-exI+1-0}{%
\isakeywordONE{thm}\isamarkupfalse%
\ gml{\isacharunderscore}{\kern0pt}exI%
\isanewline%
}%
\SNIP{Hybrids-Paper-Statements:thm:gml-exI+1-1}{%
\isa{{\isasymlbrakk}\isaconst{gml{\isacharunderscore}{\kern0pt}pib}\ \isavar{sS}\ \isavar{sEq}\ \isavar{sMem}\ \isavar{sAll}\ \isavar{W}\ \isavar{HS}\ \isavar{ent}\ \isavar{sEmp}\ \isavar{sPair}\ \isavar{sUni}\ \isavar{sPow}\ \isavar{sSep}\ \isavar{sRep}{\isacharsemicolon}{\kern0pt}\ \isavar{ent}\ \isavar{{\isasymDelta}}\ {\isacharparenleft}{\kern0pt}\isaconst{bsub}\ \isavar{v}\ \isavar{c}{\isacharparenright}{\kern0pt}{\isacharsemicolon}{\kern0pt}\ \isavar{ent}\ \isavar{{\isasymDelta}}\ {\isacharparenleft}{\kern0pt}\isavar{sS}\ \isavar{v}{\isacharparenright}{\kern0pt}{\isasymrbrakk}\ {\isasymLongrightarrow}\ \isavar{ent}\ \isavar{{\isasymDelta}}\ {\isacharparenleft}{\kern0pt}\isactrlbold {\isasymnot}\isavar{sAll}\ {\isacharparenleft}{\kern0pt}\isactrlbold {\isasymlambda}{\isacharparenleft}{\kern0pt}\isactrlbold {\isasymnot}\isavar{c}{\isacharparenright}{\kern0pt}{\isacharparenright}{\kern0pt}{\isacharparenright}{\kern0pt}}%
}%
\SNIP{Hybrids-Paper-Statements:thm:gml-fn-B+1-0}{%
\isakeywordONE{thm}\isamarkupfalse%
\ gml{\isacharunderscore}{\kern0pt}fn{\isacharunderscore}{\kern0pt}B%
\isanewline%
}%
\SNIP{Hybrids-Paper-Statements:thm:gml-fn-B+1-1}{%
\isa{{\isasymlbrakk}\isaconst{gml{\isacharunderscore}{\kern0pt}pib}\ \isavar{sS}\ \isavar{sEq}\ \isavar{sMem}\ \isavar{sAll}\ \isavar{W}\ \isavar{HS}\ \isavar{ent}\ \isavar{sEmp}\ \isavar{sPair}\ \isavar{sUni}\ \isavar{sPow}\ \isavar{sSep}\ \isavar{sRep}{\isacharsemicolon}{\kern0pt}\ \isaconst{wfcW}\ \isavar{W}\ \isavar{{\isasymDelta}}{\isacharsemicolon}{\kern0pt}\ \isavar{ent}\ \isavar{{\isasymDelta}}\ {\isacharparenleft}{\kern0pt}\isavar{sS}\ \isavar{a}{\isacharparenright}{\kern0pt}{\isacharsemicolon}{\kern0pt}\ \isavar{ent}\ \isavar{{\isasymDelta}}\ {\isacharparenleft}{\kern0pt}\isavar{sS}\ \isavar{f}{\isacharparenright}{\kern0pt}{\isasymrbrakk}\ {\isasymLongrightarrow}\ \isavar{ent}\ \isavar{{\isasymDelta}}\ {\isacharparenleft}{\kern0pt}\isaconst{gml{\isacharunderscore}{\kern0pt}pib{\isachardot}{\kern0pt}gml{\isacharunderscore}{\kern0pt}fn}\ \isavar{sEq}\ \isavar{sMem}\ \isavar{sAll}\ \isavar{sPair}\ \isavar{sUni}\ \isavar{a}\ \isavar{f}\ \isactrlbold B{\isacharparenright}{\kern0pt}}%
}%
\SNIP{Hybrids-Paper-Statements:thm:gml-funext+1-0}{%
\isakeywordONE{thm}\isamarkupfalse%
\ gml{\isacharunderscore}{\kern0pt}funext%
\isanewline%
}%
\SNIP{Hybrids-Paper-Statements:thm:gml-funext+1-1}{%
\isa{{\isasymlbrakk}\isaconst{gml{\isacharunderscore}{\kern0pt}pib}\ \isavar{sS}\ \isavar{sEq}\ \isavar{sMem}\ \isavar{sAll}\ \isavar{W}\ \isavar{HS}\ \isavar{ent}\ \isavar{sEmp}\ \isavar{sPair}\ \isavar{sUni}\ \isavar{sPow}\ \isavar{sSep}\ \isavar{sRep}{\isacharsemicolon}{\kern0pt}\ \isaconst{wfcW}\ \isavar{W}\ \isavar{{\isasymDelta}}{\isacharsemicolon}{\kern0pt}\ \isavar{ent}\ \isavar{{\isasymDelta}}\ {\isacharparenleft}{\kern0pt}\isavar{sS}\ \isavar{a}{\isacharparenright}{\kern0pt}{\isacharsemicolon}{\kern0pt}\ \isavar{W}\ \isavar{b}{\isacharsemicolon}{\kern0pt}\ {\isasymAnd}\isabound{{\isasymDelta}{\isacharprime}{\kern0pt}}\ \isabound{x}{\isachardot}{\kern0pt}\ {\isasymlbrakk}\isaconst{wfcW}\ \isavar{W}\ \isabound{{\isasymDelta}{\isacharprime}{\kern0pt}}{\isacharsemicolon}{\kern0pt}\ {\isasymAnd}\isabound{{\isasymphi}}{\isachardot}{\kern0pt}\ \isavar{ent}\ \isavar{{\isasymDelta}}\ \isabound{{\isasymphi}}\ {\isasymLongrightarrow}\ \isavar{ent}\ \isabound{{\isasymDelta}{\isacharprime}{\kern0pt}}\ \isabound{{\isasymphi}}{\isacharsemicolon}{\kern0pt}\ \isavar{ent}\ \isabound{{\isasymDelta}{\isacharprime}{\kern0pt}}\ {\isacharparenleft}{\kern0pt}\isavar{sS}\ \isabound{x}{\isacharparenright}{\kern0pt}{\isacharsemicolon}{\kern0pt}\ \isavar{ent}\ \isabound{{\isasymDelta}{\isacharprime}{\kern0pt}}\ {\isacharparenleft}{\kern0pt}\isavar{sMem}\ \isabound{x}\ \isavar{a}{\isacharparenright}{\kern0pt}{\isasymrbrakk}\ {\isasymLongrightarrow}\ \isavar{ent}\ \isabound{{\isasymDelta}{\isacharprime}{\kern0pt}}\ {\isacharparenleft}{\kern0pt}\isavar{sS}\ {\isacharparenleft}{\kern0pt}\isaconst{bsub}\ \isabound{x}\ \isavar{b}{\isacharparenright}{\kern0pt}{\isacharparenright}{\kern0pt}{\isacharsemicolon}{\kern0pt}\ \isavar{ent}\ \isavar{{\isasymDelta}}\ {\isacharparenleft}{\kern0pt}\isavar{sMem}\ \isavar{f}\ {\isacharparenleft}{\kern0pt}\isaconst{gml{\isacharunderscore}{\kern0pt}pib{\isachardot}{\kern0pt}gml{\isacharunderscore}{\kern0pt}pi}\ \isavar{sEq}\ \isavar{sMem}\ \isavar{sAll}\ \isavar{sPair}\ \isavar{sUni}\ \isavar{sPow}\ \isavar{sSep}\ \isavar{sRep}\ \isavar{a}\ \isavar{b}{\isacharparenright}{\kern0pt}{\isacharparenright}{\kern0pt}{\isacharsemicolon}{\kern0pt}\ \isavar{ent}\ \isavar{{\isasymDelta}}\ {\isacharparenleft}{\kern0pt}\isavar{sMem}\ \isavar{g}\ {\isacharparenleft}{\kern0pt}\isaconst{gml{\isacharunderscore}{\kern0pt}pib{\isachardot}{\kern0pt}gml{\isacharunderscore}{\kern0pt}pi}\ \isavar{sEq}\ \isavar{sMem}\ \isavar{sAll}\ \isavar{sPair}\ \isavar{sUni}\ \isavar{sPow}\ \isavar{sSep}\ \isavar{sRep}\ \isavar{a}\ \isavar{b}{\isacharparenright}{\kern0pt}{\isacharparenright}{\kern0pt}{\isacharsemicolon}{\kern0pt}\ {\isasymAnd}\isabound{{\isasymDelta}{\isacharprime}{\kern0pt}}\ \isabound{x}{\isachardot}{\kern0pt}\ {\isasymlbrakk}\isaconst{wfcW}\ \isavar{W}\ \isabound{{\isasymDelta}{\isacharprime}{\kern0pt}}{\isacharsemicolon}{\kern0pt}\ {\isasymAnd}\isabound{{\isasymphi}}{\isachardot}{\kern0pt}\ \isavar{ent}\ \isavar{{\isasymDelta}}\ \isabound{{\isasymphi}}\ {\isasymLongrightarrow}\ \isavar{ent}\ \isabound{{\isasymDelta}{\isacharprime}{\kern0pt}}\ \isabound{{\isasymphi}}{\isacharsemicolon}{\kern0pt}\ \isavar{ent}\ \isabound{{\isasymDelta}{\isacharprime}{\kern0pt}}\ {\isacharparenleft}{\kern0pt}\isavar{sS}\ \isabound{x}{\isacharparenright}{\kern0pt}{\isacharsemicolon}{\kern0pt}\ \isavar{ent}\ \isabound{{\isasymDelta}{\isacharprime}{\kern0pt}}\ {\isacharparenleft}{\kern0pt}\isavar{sMem}\ \isabound{x}\ \isavar{a}{\isacharparenright}{\kern0pt}{\isasymrbrakk}\ {\isasymLongrightarrow}\ \isavar{ent}\ \isabound{{\isasymDelta}{\isacharprime}{\kern0pt}}\ {\isacharparenleft}{\kern0pt}\isavar{sEq}\ {\isacharparenleft}{\kern0pt}\isaconst{gml{\isacharunderscore}{\kern0pt}pib{\isachardot}{\kern0pt}gml{\isacharunderscore}{\kern0pt}app}\ \isavar{sMem}\ \isavar{sPair}\ \isavar{sUni}\ \isavar{sSep}\ \isavar{f}\ \isabound{x}{\isacharparenright}{\kern0pt}\ {\isacharparenleft}{\kern0pt}\isaconst{gml{\isacharunderscore}{\kern0pt}pib{\isachardot}{\kern0pt}gml{\isacharunderscore}{\kern0pt}app}\ \isavar{sMem}\ \isavar{sPair}\ \isavar{sUni}\ \isavar{sSep}\ \isavar{g}\ \isabound{x}{\isacharparenright}{\kern0pt}{\isacharparenright}{\kern0pt}{\isasymrbrakk}\ {\isasymLongrightarrow}\ \isavar{ent}\ \isavar{{\isasymDelta}}\ {\isacharparenleft}{\kern0pt}\isavar{sEq}\ \isavar{f}\ \isavar{g}{\isacharparenright}{\kern0pt}}%
}%
\SNIP{Hybrids-Paper-Statements:thm:gml-funext-sub+1-0}{%
\isakeywordONE{thm}\isamarkupfalse%
\ gml{\isacharunderscore}{\kern0pt}funext{\isacharunderscore}{\kern0pt}sub%
\isanewline%
}%
\SNIP{Hybrids-Paper-Statements:thm:gml-funext-sub+1-1}{%
\isa{{\isasymlbrakk}\isaconst{gml{\isacharunderscore}{\kern0pt}pib}\ \isavar{sS}\ \isavar{sEq}\ \isavar{sMem}\ \isavar{sAll}\ \isavar{W}\ \isavar{HS}\ \isavar{ent}\ \isavar{sEmp}\ \isavar{sPair}\ \isavar{sUni}\ \isavar{sPow}\ \isavar{sSep}\ \isavar{sRep}{\isacharsemicolon}{\kern0pt}\ \isaconst{wfcW}\ \isavar{W}\ \isavar{{\isasymDelta}}{\isacharsemicolon}{\kern0pt}\ \isavar{ent}\ \isavar{{\isasymDelta}}\ {\isacharparenleft}{\kern0pt}\isavar{sS}\ \isavar{a}{\isacharparenright}{\kern0pt}{\isacharsemicolon}{\kern0pt}\ \isavar{W}\ \isavar{b}{\isacharsemicolon}{\kern0pt}\ {\isasymAnd}\isabound{{\isasymDelta}{\isacharprime}{\kern0pt}}\ \isabound{x}{\isachardot}{\kern0pt}\ {\isasymlbrakk}\isaconst{wfcW}\ \isavar{W}\ \isabound{{\isasymDelta}{\isacharprime}{\kern0pt}}{\isacharsemicolon}{\kern0pt}\ {\isasymAnd}\isabound{{\isasymphi}}{\isachardot}{\kern0pt}\ \isavar{ent}\ \isavar{{\isasymDelta}}\ \isabound{{\isasymphi}}\ {\isasymLongrightarrow}\ \isavar{ent}\ \isabound{{\isasymDelta}{\isacharprime}{\kern0pt}}\ \isabound{{\isasymphi}}{\isacharsemicolon}{\kern0pt}\ \isavar{ent}\ \isabound{{\isasymDelta}{\isacharprime}{\kern0pt}}\ {\isacharparenleft}{\kern0pt}\isavar{sS}\ \isabound{x}{\isacharparenright}{\kern0pt}{\isacharsemicolon}{\kern0pt}\ \isavar{ent}\ \isabound{{\isasymDelta}{\isacharprime}{\kern0pt}}\ {\isacharparenleft}{\kern0pt}\isavar{sMem}\ \isabound{x}\ \isavar{a}{\isacharparenright}{\kern0pt}{\isasymrbrakk}\ {\isasymLongrightarrow}\ \isavar{ent}\ \isabound{{\isasymDelta}{\isacharprime}{\kern0pt}}\ {\isacharparenleft}{\kern0pt}\isavar{sS}\ {\isacharparenleft}{\kern0pt}\isaconst{bsub}\ \isabound{x}\ \isavar{b}{\isacharparenright}{\kern0pt}{\isacharparenright}{\kern0pt}{\isacharsemicolon}{\kern0pt}\ \isavar{ent}\ \isavar{{\isasymDelta}}\ {\isacharparenleft}{\kern0pt}\isavar{sMem}\ \isavar{f}\ {\isacharparenleft}{\kern0pt}\isaconst{gml{\isacharunderscore}{\kern0pt}pib{\isachardot}{\kern0pt}gml{\isacharunderscore}{\kern0pt}pi}\ \isavar{sEq}\ \isavar{sMem}\ \isavar{sAll}\ \isavar{sPair}\ \isavar{sUni}\ \isavar{sPow}\ \isavar{sSep}\ \isavar{sRep}\ \isavar{a}\ \isavar{b}{\isacharparenright}{\kern0pt}{\isacharparenright}{\kern0pt}{\isacharsemicolon}{\kern0pt}\ \isavar{ent}\ \isavar{{\isasymDelta}}\ {\isacharparenleft}{\kern0pt}\isavar{sMem}\ \isavar{g}\ {\isacharparenleft}{\kern0pt}\isaconst{gml{\isacharunderscore}{\kern0pt}pib{\isachardot}{\kern0pt}gml{\isacharunderscore}{\kern0pt}pi}\ \isavar{sEq}\ \isavar{sMem}\ \isavar{sAll}\ \isavar{sPair}\ \isavar{sUni}\ \isavar{sPow}\ \isavar{sSep}\ \isavar{sRep}\ \isavar{a}\ \isavar{b}{\isacharparenright}{\kern0pt}{\isacharparenright}{\kern0pt}{\isacharsemicolon}{\kern0pt}\ {\isasymAnd}\isabound{{\isasymDelta}{\isacharprime}{\kern0pt}}\ \isabound{x}{\isachardot}{\kern0pt}\ {\isasymlbrakk}\isaconst{wfcW}\ \isavar{W}\ \isabound{{\isasymDelta}{\isacharprime}{\kern0pt}}{\isacharsemicolon}{\kern0pt}\ {\isasymAnd}\isabound{{\isasymphi}}{\isachardot}{\kern0pt}\ \isavar{ent}\ \isavar{{\isasymDelta}}\ \isabound{{\isasymphi}}\ {\isasymLongrightarrow}\ \isavar{ent}\ \isabound{{\isasymDelta}{\isacharprime}{\kern0pt}}\ \isabound{{\isasymphi}}{\isacharsemicolon}{\kern0pt}\ \isavar{ent}\ \isabound{{\isasymDelta}{\isacharprime}{\kern0pt}}\ {\isacharparenleft}{\kern0pt}\isavar{sS}\ \isabound{x}{\isacharparenright}{\kern0pt}{\isacharsemicolon}{\kern0pt}\ \isavar{ent}\ \isabound{{\isasymDelta}{\isacharprime}{\kern0pt}}\ {\isacharparenleft}{\kern0pt}\isavar{sMem}\ \isabound{x}\ \isavar{a}{\isacharparenright}{\kern0pt}{\isasymrbrakk}\ {\isasymLongrightarrow}\ \isavar{ent}\ \isabound{{\isasymDelta}{\isacharprime}{\kern0pt}}\ {\isacharparenleft}{\kern0pt}\isavar{sEq}\ {\isacharparenleft}{\kern0pt}\isaconst{gml{\isacharunderscore}{\kern0pt}pib{\isachardot}{\kern0pt}gml{\isacharunderscore}{\kern0pt}app}\ \isavar{sMem}\ \isavar{sPair}\ \isavar{sUni}\ \isavar{sSep}\ \isavar{f}\ \isabound{x}{\isacharparenright}{\kern0pt}\ {\isacharparenleft}{\kern0pt}\isaconst{gml{\isacharunderscore}{\kern0pt}pib{\isachardot}{\kern0pt}gml{\isacharunderscore}{\kern0pt}app}\ \isavar{sMem}\ \isavar{sPair}\ \isavar{sUni}\ \isavar{sSep}\ \isavar{g}\ \isabound{x}{\isacharparenright}{\kern0pt}{\isacharparenright}{\kern0pt}{\isacharsemicolon}{\kern0pt}\ \isaconst{wfcW}\ \isavar{W}\ \isavar{{\isasymDelta}{\isadigit{1}}{\isachardot}{\kern0pt}{\isadigit{0}}}{\isacharsemicolon}{\kern0pt}\ {\isasymAnd}\isabound{{\isasymphi}}{\isachardot}{\kern0pt}\ \isavar{ent}\ \isavar{{\isasymDelta}}\ \isabound{{\isasymphi}}\ {\isasymLongrightarrow}\ \isavar{ent}\ \isavar{{\isasymDelta}{\isadigit{1}}{\isachardot}{\kern0pt}{\isadigit{0}}}\ \isabound{{\isasymphi}}{\isacharsemicolon}{\kern0pt}\ \isavar{ent}\ \isavar{{\isasymDelta}{\isadigit{1}}{\isachardot}{\kern0pt}{\isadigit{0}}}\ {\isacharparenleft}{\kern0pt}\isavar{sMem}\ \isavar{w}\ \isavar{f}{\isacharparenright}{\kern0pt}{\isasymrbrakk}\ {\isasymLongrightarrow}\ \isavar{ent}\ \isavar{{\isasymDelta}{\isadigit{1}}{\isachardot}{\kern0pt}{\isadigit{0}}}\ {\isacharparenleft}{\kern0pt}\isavar{sMem}\ \isavar{w}\ \isavar{g}{\isacharparenright}{\kern0pt}}%
}%
\SNIP{Hybrids-Paper-Statements:thm:gml-id-refl+1-0}{%
\isakeywordONE{thm}\isamarkupfalse%
\ gml{\isacharunderscore}{\kern0pt}id{\isacharunderscore}{\kern0pt}refl%
\isanewline%
}%
\SNIP{Hybrids-Paper-Statements:thm:gml-id-refl+1-1}{%
\isa{{\isasymlbrakk}\isaconst{gml{\isacharunderscore}{\kern0pt}pib}\ \isavar{sS}\ \isavar{sEq}\ \isavar{sMem}\ \isavar{sAll}\ \isavar{W}\ \isavar{HS}\ \isavar{ent}\ \isavar{sEmp}\ \isavar{sPair}\ \isavar{sUni}\ \isavar{sPow}\ \isavar{sSep}\ \isavar{sRep}{\isacharsemicolon}{\kern0pt}\ \isaconst{wfcW}\ \isavar{W}\ \isavar{{\isasymDelta}}{\isacharsemicolon}{\kern0pt}\ \isavar{ent}\ \isavar{{\isasymDelta}}\ {\isacharparenleft}{\kern0pt}\isavar{sS}\ \isavar{x}{\isacharparenright}{\kern0pt}{\isacharsemicolon}{\kern0pt}\ \isavar{ent}\ \isavar{{\isasymDelta}}\ {\isacharparenleft}{\kern0pt}\isavar{sS}\ \isavar{y}{\isacharparenright}{\kern0pt}{\isacharsemicolon}{\kern0pt}\ \isavar{ent}\ \isavar{{\isasymDelta}}\ {\isacharparenleft}{\kern0pt}\isavar{sMem}\ \isavar{c}\ {\isacharparenleft}{\kern0pt}\isaconst{gml{\isacharunderscore}{\kern0pt}pib{\isachardot}{\kern0pt}gml{\isacharunderscore}{\kern0pt}idS}\ \isavar{sEq}\ \isavar{sEmp}\ \isavar{sPair}\ \isavar{sSep}\ \isavar{x}\ \isavar{y}{\isacharparenright}{\kern0pt}{\isacharparenright}{\kern0pt}{\isasymrbrakk}\ {\isasymLongrightarrow}\ \isavar{ent}\ \isavar{{\isasymDelta}}\ {\isacharparenleft}{\kern0pt}\isavar{sEq}\ \isavar{x}\ \isavar{y}{\isacharparenright}{\kern0pt}}%
}%
\SNIP{Hybrids-Paper-Statements:thm:gml-id-uip+1-0}{%
\isakeywordONE{thm}\isamarkupfalse%
\ gml{\isacharunderscore}{\kern0pt}id{\isacharunderscore}{\kern0pt}uip%
\isanewline%
}%
\SNIP{Hybrids-Paper-Statements:thm:gml-id-uip+1-1}{%
\isa{{\isasymlbrakk}\isaconst{gml{\isacharunderscore}{\kern0pt}pib}\ \isavar{sS}\ \isavar{sEq}\ \isavar{sMem}\ \isavar{sAll}\ \isavar{W}\ \isavar{HS}\ \isavar{ent}\ \isavar{sEmp}\ \isavar{sPair}\ \isavar{sUni}\ \isavar{sPow}\ \isavar{sSep}\ \isavar{sRep}{\isacharsemicolon}{\kern0pt}\ \isaconst{wfcW}\ \isavar{W}\ \isavar{{\isasymDelta}}{\isacharsemicolon}{\kern0pt}\ \isavar{ent}\ \isavar{{\isasymDelta}}\ {\isacharparenleft}{\kern0pt}\isavar{sS}\ \isavar{x}{\isacharparenright}{\kern0pt}{\isacharsemicolon}{\kern0pt}\ \isavar{ent}\ \isavar{{\isasymDelta}}\ {\isacharparenleft}{\kern0pt}\isavar{sS}\ \isavar{y}{\isacharparenright}{\kern0pt}{\isacharsemicolon}{\kern0pt}\ \isavar{ent}\ \isavar{{\isasymDelta}}\ {\isacharparenleft}{\kern0pt}\isavar{sMem}\ \isavar{c}\ {\isacharparenleft}{\kern0pt}\isaconst{gml{\isacharunderscore}{\kern0pt}pib{\isachardot}{\kern0pt}gml{\isacharunderscore}{\kern0pt}idS}\ \isavar{sEq}\ \isavar{sEmp}\ \isavar{sPair}\ \isavar{sSep}\ \isavar{x}\ \isavar{y}{\isacharparenright}{\kern0pt}{\isacharparenright}{\kern0pt}{\isasymrbrakk}\ {\isasymLongrightarrow}\ \isavar{ent}\ \isavar{{\isasymDelta}}\ {\isacharparenleft}{\kern0pt}\isavar{sEq}\ \isavar{c}\ \isavar{sEmp}{\isacharparenright}{\kern0pt}}%
}%
\SNIP{Hybrids-Paper-Statements:thm:gml-impI+1-0}{%
\isakeywordONE{thm}\isamarkupfalse%
\ gml{\isacharunderscore}{\kern0pt}impI%
\isanewline%
}%
\SNIP{Hybrids-Paper-Statements:thm:gml-impI+1-1}{%
\isa{{\isasymlbrakk}\isaconst{gml{\isacharunderscore}{\kern0pt}pib}\ \isavar{sS}\ \isavar{sEq}\ \isavar{sMem}\ \isavar{sAll}\ \isavar{W}\ \isavar{HS}\ \isavar{ent}\ \isavar{sEmp}\ \isavar{sPair}\ \isavar{sUni}\ \isavar{sPow}\ \isavar{sSep}\ \isavar{sRep}{\isacharsemicolon}{\kern0pt}\ \isaconst{wfcW}\ \isavar{W}\ \isavar{{\isasymDelta}}{\isacharsemicolon}{\kern0pt}\ \isavar{ent}\ \isavar{{\isasymDelta}}\ {\isacharparenleft}{\kern0pt}\isavar{p}\ \isactrlbold B{\isacharparenright}{\kern0pt}{\isacharsemicolon}{\kern0pt}\ {\isasymAnd}\isabound{{\isasymDelta}{\isacharprime}{\kern0pt}}{\isachardot}{\kern0pt}\ {\isasymlbrakk}\isaconst{wfcW}\ \isavar{W}\ \isabound{{\isasymDelta}{\isacharprime}{\kern0pt}}{\isacharsemicolon}{\kern0pt}\ {\isasymAnd}\isabound{{\isasymphi}}{\isachardot}{\kern0pt}\ \isavar{ent}\ \isavar{{\isasymDelta}}\ \isabound{{\isasymphi}}\ {\isasymLongrightarrow}\ \isavar{ent}\ \isabound{{\isasymDelta}{\isacharprime}{\kern0pt}}\ \isabound{{\isasymphi}}{\isacharsemicolon}{\kern0pt}\ \isavar{ent}\ \isabound{{\isasymDelta}{\isacharprime}{\kern0pt}}\ \isavar{p}{\isasymrbrakk}\ {\isasymLongrightarrow}\ \isavar{ent}\ \isabound{{\isasymDelta}{\isacharprime}{\kern0pt}}\ \isavar{q}{\isasymrbrakk}\ {\isasymLongrightarrow}\ \isavar{ent}\ \isavar{{\isasymDelta}}\ {\isacharparenleft}{\kern0pt}\isavar{p}\ \isactrlbold {\isasymlongrightarrow}\ \isavar{q}{\isacharparenright}{\kern0pt}}%
}%
\SNIP{Hybrids-Paper-Statements:thm:gml-kp-S+1-0}{%
\isakeywordONE{thm}\isamarkupfalse%
\ gml{\isacharunderscore}{\kern0pt}kp{\isacharunderscore}{\kern0pt}S%
\isanewline%
}%
\SNIP{Hybrids-Paper-Statements:thm:gml-kp-S+1-1}{%
\isa{{\isasymlbrakk}\isaconst{gml{\isacharunderscore}{\kern0pt}pib}\ \isavar{sS}\ \isavar{sEq}\ \isavar{sMem}\ \isavar{sAll}\ \isavar{W}\ \isavar{HS}\ \isavar{ent}\ \isavar{sEmp}\ \isavar{sPair}\ \isavar{sUni}\ \isavar{sPow}\ \isavar{sSep}\ \isavar{sRep}{\isacharsemicolon}{\kern0pt}\ \isavar{ent}\ \isavar{{\isasymDelta}}\ {\isacharparenleft}{\kern0pt}\isavar{sS}\ \isavar{x}{\isacharparenright}{\kern0pt}{\isacharsemicolon}{\kern0pt}\ \isavar{ent}\ \isavar{{\isasymDelta}}\ {\isacharparenleft}{\kern0pt}\isavar{sS}\ \isavar{y}{\isacharparenright}{\kern0pt}{\isasymrbrakk}\ {\isasymLongrightarrow}\ \isavar{ent}\ \isavar{{\isasymDelta}}\ {\isacharparenleft}{\kern0pt}\isavar{sS}\ {\isacharparenleft}{\kern0pt}\isaconst{gml{\isacharunderscore}{\kern0pt}pib{\isachardot}{\kern0pt}gml{\isacharunderscore}{\kern0pt}kp}\ \isavar{sPair}\ \isavar{x}\ \isavar{y}{\isacharparenright}{\kern0pt}{\isacharparenright}{\kern0pt}}%
}%
\SNIP{Hybrids-Paper-Statements:thm:gml-kp-inj1+1-0}{%
\isakeywordONE{thm}\isamarkupfalse%
\ gml{\isacharunderscore}{\kern0pt}kp{\isacharunderscore}{\kern0pt}inj{\isadigit{1}}%
\isanewline%
}%
\SNIP{Hybrids-Paper-Statements:thm:gml-kp-inj1+1-1}{%
\isa{{\isasymlbrakk}\isaconst{gml{\isacharunderscore}{\kern0pt}pib}\ \isavar{sS}\ \isavar{sEq}\ \isavar{sMem}\ \isavar{sAll}\ \isavar{W}\ \isavar{HS}\ \isavar{ent}\ \isavar{sEmp}\ \isavar{sPair}\ \isavar{sUni}\ \isavar{sPow}\ \isavar{sSep}\ \isavar{sRep}{\isacharsemicolon}{\kern0pt}\ \isaconst{wfcW}\ \isavar{W}\ \isavar{{\isasymDelta}}{\isacharsemicolon}{\kern0pt}\ \isavar{ent}\ \isavar{{\isasymDelta}}\ {\isacharparenleft}{\kern0pt}\isavar{sEq}\ {\isacharparenleft}{\kern0pt}\isaconst{gml{\isacharunderscore}{\kern0pt}pib{\isachardot}{\kern0pt}gml{\isacharunderscore}{\kern0pt}kp}\ \isavar{sPair}\ \isavar{a}\ \isavar{y}{\isacharparenright}{\kern0pt}\ {\isacharparenleft}{\kern0pt}\isaconst{gml{\isacharunderscore}{\kern0pt}pib{\isachardot}{\kern0pt}gml{\isacharunderscore}{\kern0pt}kp}\ \isavar{sPair}\ \isavar{x}\ \isavar{z}{\isacharparenright}{\kern0pt}{\isacharparenright}{\kern0pt}{\isacharsemicolon}{\kern0pt}\ \isavar{ent}\ \isavar{{\isasymDelta}}\ {\isacharparenleft}{\kern0pt}\isavar{sS}\ \isavar{a}{\isacharparenright}{\kern0pt}{\isacharsemicolon}{\kern0pt}\ \isavar{ent}\ \isavar{{\isasymDelta}}\ {\isacharparenleft}{\kern0pt}\isavar{sS}\ \isavar{y}{\isacharparenright}{\kern0pt}{\isacharsemicolon}{\kern0pt}\ \isavar{ent}\ \isavar{{\isasymDelta}}\ {\isacharparenleft}{\kern0pt}\isavar{sS}\ \isavar{x}{\isacharparenright}{\kern0pt}{\isacharsemicolon}{\kern0pt}\ \isavar{ent}\ \isavar{{\isasymDelta}}\ {\isacharparenleft}{\kern0pt}\isavar{sS}\ \isavar{z}{\isacharparenright}{\kern0pt}{\isasymrbrakk}\ {\isasymLongrightarrow}\ \isavar{ent}\ \isavar{{\isasymDelta}}\ {\isacharparenleft}{\kern0pt}\isavar{sEq}\ \isavar{a}\ \isavar{x}{\isacharparenright}{\kern0pt}}%
}%
\SNIP{Hybrids-Paper-Statements:thm:gml-kp-inj2+1-0}{%
\isakeywordONE{thm}\isamarkupfalse%
\ gml{\isacharunderscore}{\kern0pt}kp{\isacharunderscore}{\kern0pt}inj{\isadigit{2}}%
\isanewline%
}%
\SNIP{Hybrids-Paper-Statements:thm:gml-kp-inj2+1-1}{%
\isa{{\isasymlbrakk}\isaconst{gml{\isacharunderscore}{\kern0pt}pib}\ \isavar{sS}\ \isavar{sEq}\ \isavar{sMem}\ \isavar{sAll}\ \isavar{W}\ \isavar{HS}\ \isavar{ent}\ \isavar{sEmp}\ \isavar{sPair}\ \isavar{sUni}\ \isavar{sPow}\ \isavar{sSep}\ \isavar{sRep}{\isacharsemicolon}{\kern0pt}\ \isaconst{wfcW}\ \isavar{W}\ \isavar{{\isasymDelta}}{\isacharsemicolon}{\kern0pt}\ \isavar{ent}\ \isavar{{\isasymDelta}}\ {\isacharparenleft}{\kern0pt}\isavar{sEq}\ {\isacharparenleft}{\kern0pt}\isaconst{gml{\isacharunderscore}{\kern0pt}pib{\isachardot}{\kern0pt}gml{\isacharunderscore}{\kern0pt}kp}\ \isavar{sPair}\ \isavar{a}\ \isavar{y}{\isacharparenright}{\kern0pt}\ {\isacharparenleft}{\kern0pt}\isaconst{gml{\isacharunderscore}{\kern0pt}pib{\isachardot}{\kern0pt}gml{\isacharunderscore}{\kern0pt}kp}\ \isavar{sPair}\ \isavar{x}\ \isavar{z}{\isacharparenright}{\kern0pt}{\isacharparenright}{\kern0pt}{\isacharsemicolon}{\kern0pt}\ \isavar{ent}\ \isavar{{\isasymDelta}}\ {\isacharparenleft}{\kern0pt}\isavar{sS}\ \isavar{a}{\isacharparenright}{\kern0pt}{\isacharsemicolon}{\kern0pt}\ \isavar{ent}\ \isavar{{\isasymDelta}}\ {\isacharparenleft}{\kern0pt}\isavar{sS}\ \isavar{y}{\isacharparenright}{\kern0pt}{\isacharsemicolon}{\kern0pt}\ \isavar{ent}\ \isavar{{\isasymDelta}}\ {\isacharparenleft}{\kern0pt}\isavar{sS}\ \isavar{x}{\isacharparenright}{\kern0pt}{\isacharsemicolon}{\kern0pt}\ \isavar{ent}\ \isavar{{\isasymDelta}}\ {\isacharparenleft}{\kern0pt}\isavar{sS}\ \isavar{z}{\isacharparenright}{\kern0pt}{\isasymrbrakk}\ {\isasymLongrightarrow}\ \isavar{ent}\ \isavar{{\isasymDelta}}\ {\isacharparenleft}{\kern0pt}\isavar{sEq}\ \isavar{y}\ \isavar{z}{\isacharparenright}{\kern0pt}}%
}%
\SNIP{Hybrids-Paper-Statements:thm:gml-kp-snd-or+1-0}{%
\isakeywordONE{thm}\isamarkupfalse%
\ gml{\isacharunderscore}{\kern0pt}kp{\isacharunderscore}{\kern0pt}snd{\isacharunderscore}{\kern0pt}or%
\isanewline%
}%
\SNIP{Hybrids-Paper-Statements:thm:gml-kp-snd-or+1-1}{%
\isa{{\isasymlbrakk}\isaconst{gml{\isacharunderscore}{\kern0pt}pib}\ \isavar{sS}\ \isavar{sEq}\ \isavar{sMem}\ \isavar{sAll}\ \isavar{W}\ \isavar{HS}\ \isavar{ent}\ \isavar{sEmp}\ \isavar{sPair}\ \isavar{sUni}\ \isavar{sPow}\ \isavar{sSep}\ \isavar{sRep}{\isacharsemicolon}{\kern0pt}\ \isaconst{wfcW}\ \isavar{W}\ \isavar{{\isasymDelta}}{\isacharsemicolon}{\kern0pt}\ \isavar{ent}\ \isavar{{\isasymDelta}}\ {\isacharparenleft}{\kern0pt}\isavar{sEq}\ {\isacharparenleft}{\kern0pt}\isaconst{gml{\isacharunderscore}{\kern0pt}pib{\isachardot}{\kern0pt}gml{\isacharunderscore}{\kern0pt}kp}\ \isavar{sPair}\ \isavar{a}\ \isavar{y}{\isacharparenright}{\kern0pt}\ {\isacharparenleft}{\kern0pt}\isaconst{gml{\isacharunderscore}{\kern0pt}pib{\isachardot}{\kern0pt}gml{\isacharunderscore}{\kern0pt}kp}\ \isavar{sPair}\ \isavar{x}\ \isavar{z}{\isacharparenright}{\kern0pt}{\isacharparenright}{\kern0pt}{\isacharsemicolon}{\kern0pt}\ \isavar{ent}\ \isavar{{\isasymDelta}}\ {\isacharparenleft}{\kern0pt}\isavar{sS}\ \isavar{a}{\isacharparenright}{\kern0pt}{\isacharsemicolon}{\kern0pt}\ \isavar{ent}\ \isavar{{\isasymDelta}}\ {\isacharparenleft}{\kern0pt}\isavar{sS}\ \isavar{y}{\isacharparenright}{\kern0pt}{\isacharsemicolon}{\kern0pt}\ \isavar{ent}\ \isavar{{\isasymDelta}}\ {\isacharparenleft}{\kern0pt}\isavar{sS}\ \isavar{x}{\isacharparenright}{\kern0pt}{\isacharsemicolon}{\kern0pt}\ \isavar{ent}\ \isavar{{\isasymDelta}}\ {\isacharparenleft}{\kern0pt}\isavar{sS}\ \isavar{z}{\isacharparenright}{\kern0pt}{\isasymrbrakk}\ {\isasymLongrightarrow}\ \isavar{ent}\ \isavar{{\isasymDelta}}\ {\isacharparenleft}{\kern0pt}\isavar{sEq}\ \isavar{y}\ \isavar{x}\ \isactrlbold {\isasymor}\ \isavar{sEq}\ \isavar{y}\ \isavar{z}{\isacharparenright}{\kern0pt}}%
}%
\SNIP{Hybrids-Paper-Statements:thm:gml-lam-cong+1-0}{%
\isakeywordONE{thm}\isamarkupfalse%
\ gml{\isacharunderscore}{\kern0pt}lam{\isacharunderscore}{\kern0pt}cong%
\isanewline%
}%
\SNIP{Hybrids-Paper-Statements:thm:gml-lam-cong+1-1}{%
\isa{{\isasymlbrakk}\isaconst{gml{\isacharunderscore}{\kern0pt}pib}\ \isavar{sS}\ \isavar{sEq}\ \isavar{sMem}\ \isavar{sAll}\ \isavar{W}\ \isavar{HS}\ \isavar{ent}\ \isavar{sEmp}\ \isavar{sPair}\ \isavar{sUni}\ \isavar{sPow}\ \isavar{sSep}\ \isavar{sRep}{\isacharsemicolon}{\kern0pt}\ \isaconst{wfcW}\ \isavar{W}\ \isavar{{\isasymDelta}}{\isacharsemicolon}{\kern0pt}\ \isavar{ent}\ \isavar{{\isasymDelta}}\ {\isacharparenleft}{\kern0pt}\isavar{sS}\ \isavar{a}{\isacharparenright}{\kern0pt}{\isacharsemicolon}{\kern0pt}\ \isavar{W}\ \isavar{b}{\isacharsemicolon}{\kern0pt}\ \isavar{W}\ \isavar{t}{\isacharsemicolon}{\kern0pt}\ \isavar{W}\ \isavar{t{\isacharprime}{\kern0pt}}{\isacharsemicolon}{\kern0pt}\ {\isasymAnd}\isabound{{\isasymDelta}{\isacharprime}{\kern0pt}}\ \isabound{x}{\isachardot}{\kern0pt}\ {\isasymlbrakk}\isaconst{wfcW}\ \isavar{W}\ \isabound{{\isasymDelta}{\isacharprime}{\kern0pt}}{\isacharsemicolon}{\kern0pt}\ {\isasymAnd}\isabound{{\isasymphi}}{\isachardot}{\kern0pt}\ \isavar{ent}\ \isavar{{\isasymDelta}}\ \isabound{{\isasymphi}}\ {\isasymLongrightarrow}\ \isavar{ent}\ \isabound{{\isasymDelta}{\isacharprime}{\kern0pt}}\ \isabound{{\isasymphi}}{\isacharsemicolon}{\kern0pt}\ \isavar{ent}\ \isabound{{\isasymDelta}{\isacharprime}{\kern0pt}}\ {\isacharparenleft}{\kern0pt}\isavar{sS}\ \isabound{x}{\isacharparenright}{\kern0pt}{\isacharsemicolon}{\kern0pt}\ \isavar{ent}\ \isabound{{\isasymDelta}{\isacharprime}{\kern0pt}}\ {\isacharparenleft}{\kern0pt}\isavar{sMem}\ \isabound{x}\ \isavar{a}{\isacharparenright}{\kern0pt}{\isasymrbrakk}\ {\isasymLongrightarrow}\ \isavar{ent}\ \isabound{{\isasymDelta}{\isacharprime}{\kern0pt}}\ {\isacharparenleft}{\kern0pt}\isavar{sS}\ {\isacharparenleft}{\kern0pt}\isaconst{bsub}\ \isabound{x}\ \isavar{b}{\isacharparenright}{\kern0pt}{\isacharparenright}{\kern0pt}{\isacharsemicolon}{\kern0pt}\ {\isasymAnd}\isabound{{\isasymDelta}{\isacharprime}{\kern0pt}}\ \isabound{x}{\isachardot}{\kern0pt}\ {\isasymlbrakk}\isaconst{wfcW}\ \isavar{W}\ \isabound{{\isasymDelta}{\isacharprime}{\kern0pt}}{\isacharsemicolon}{\kern0pt}\ {\isasymAnd}\isabound{{\isasymphi}}{\isachardot}{\kern0pt}\ \isavar{ent}\ \isavar{{\isasymDelta}}\ \isabound{{\isasymphi}}\ {\isasymLongrightarrow}\ \isavar{ent}\ \isabound{{\isasymDelta}{\isacharprime}{\kern0pt}}\ \isabound{{\isasymphi}}{\isacharsemicolon}{\kern0pt}\ \isavar{ent}\ \isabound{{\isasymDelta}{\isacharprime}{\kern0pt}}\ {\isacharparenleft}{\kern0pt}\isavar{sS}\ \isabound{x}{\isacharparenright}{\kern0pt}{\isacharsemicolon}{\kern0pt}\ \isavar{ent}\ \isabound{{\isasymDelta}{\isacharprime}{\kern0pt}}\ {\isacharparenleft}{\kern0pt}\isavar{sMem}\ \isabound{x}\ \isavar{a}{\isacharparenright}{\kern0pt}{\isasymrbrakk}\ {\isasymLongrightarrow}\ \isavar{ent}\ \isabound{{\isasymDelta}{\isacharprime}{\kern0pt}}\ {\isacharparenleft}{\kern0pt}\isavar{sMem}\ {\isacharparenleft}{\kern0pt}\isaconst{bsub}\ \isabound{x}\ \isavar{t}{\isacharparenright}{\kern0pt}\ {\isacharparenleft}{\kern0pt}\isaconst{bsub}\ \isabound{x}\ \isavar{b}{\isacharparenright}{\kern0pt}{\isacharparenright}{\kern0pt}{\isacharsemicolon}{\kern0pt}\ {\isasymAnd}\isabound{{\isasymDelta}{\isacharprime}{\kern0pt}}\ \isabound{x}{\isachardot}{\kern0pt}\ {\isasymlbrakk}\isaconst{wfcW}\ \isavar{W}\ \isabound{{\isasymDelta}{\isacharprime}{\kern0pt}}{\isacharsemicolon}{\kern0pt}\ {\isasymAnd}\isabound{{\isasymphi}}{\isachardot}{\kern0pt}\ \isavar{ent}\ \isavar{{\isasymDelta}}\ \isabound{{\isasymphi}}\ {\isasymLongrightarrow}\ \isavar{ent}\ \isabound{{\isasymDelta}{\isacharprime}{\kern0pt}}\ \isabound{{\isasymphi}}{\isacharsemicolon}{\kern0pt}\ \isavar{ent}\ \isabound{{\isasymDelta}{\isacharprime}{\kern0pt}}\ {\isacharparenleft}{\kern0pt}\isavar{sS}\ \isabound{x}{\isacharparenright}{\kern0pt}{\isacharsemicolon}{\kern0pt}\ \isavar{ent}\ \isabound{{\isasymDelta}{\isacharprime}{\kern0pt}}\ {\isacharparenleft}{\kern0pt}\isavar{sMem}\ \isabound{x}\ \isavar{a}{\isacharparenright}{\kern0pt}{\isasymrbrakk}\ {\isasymLongrightarrow}\ \isavar{ent}\ \isabound{{\isasymDelta}{\isacharprime}{\kern0pt}}\ {\isacharparenleft}{\kern0pt}\isavar{sMem}\ {\isacharparenleft}{\kern0pt}\isaconst{bsub}\ \isabound{x}\ \isavar{t{\isacharprime}{\kern0pt}}{\isacharparenright}{\kern0pt}\ {\isacharparenleft}{\kern0pt}\isaconst{bsub}\ \isabound{x}\ \isavar{b}{\isacharparenright}{\kern0pt}{\isacharparenright}{\kern0pt}{\isacharsemicolon}{\kern0pt}\ {\isasymAnd}\isabound{{\isasymDelta}{\isacharprime}{\kern0pt}}\ \isabound{x}{\isachardot}{\kern0pt}\ {\isasymlbrakk}\isaconst{wfcW}\ \isavar{W}\ \isabound{{\isasymDelta}{\isacharprime}{\kern0pt}}{\isacharsemicolon}{\kern0pt}\ {\isasymAnd}\isabound{{\isasymphi}}{\isachardot}{\kern0pt}\ \isavar{ent}\ \isavar{{\isasymDelta}}\ \isabound{{\isasymphi}}\ {\isasymLongrightarrow}\ \isavar{ent}\ \isabound{{\isasymDelta}{\isacharprime}{\kern0pt}}\ \isabound{{\isasymphi}}{\isacharsemicolon}{\kern0pt}\ \isavar{ent}\ \isabound{{\isasymDelta}{\isacharprime}{\kern0pt}}\ {\isacharparenleft}{\kern0pt}\isavar{sS}\ \isabound{x}{\isacharparenright}{\kern0pt}{\isacharsemicolon}{\kern0pt}\ \isavar{ent}\ \isabound{{\isasymDelta}{\isacharprime}{\kern0pt}}\ {\isacharparenleft}{\kern0pt}\isavar{sMem}\ \isabound{x}\ \isavar{a}{\isacharparenright}{\kern0pt}{\isasymrbrakk}\ {\isasymLongrightarrow}\ \isavar{ent}\ \isabound{{\isasymDelta}{\isacharprime}{\kern0pt}}\ {\isacharparenleft}{\kern0pt}\isavar{sEq}\ {\isacharparenleft}{\kern0pt}\isaconst{bsub}\ \isabound{x}\ \isavar{t}{\isacharparenright}{\kern0pt}\ {\isacharparenleft}{\kern0pt}\isaconst{bsub}\ \isabound{x}\ \isavar{t{\isacharprime}{\kern0pt}}{\isacharparenright}{\kern0pt}{\isacharparenright}{\kern0pt}{\isasymrbrakk}\ {\isasymLongrightarrow}\ \isavar{ent}\ \isavar{{\isasymDelta}}\ {\isacharparenleft}{\kern0pt}\isavar{sEq}\ {\isacharparenleft}{\kern0pt}\isaconst{gml{\isacharunderscore}{\kern0pt}pib{\isachardot}{\kern0pt}gml{\isacharunderscore}{\kern0pt}lam}\ \isavar{sPair}\ \isavar{sRep}\ \isavar{a}\ \isavar{t}{\isacharparenright}{\kern0pt}\ {\isacharparenleft}{\kern0pt}\isaconst{gml{\isacharunderscore}{\kern0pt}pib{\isachardot}{\kern0pt}gml{\isacharunderscore}{\kern0pt}lam}\ \isavar{sPair}\ \isavar{sRep}\ \isavar{a}\ \isavar{t{\isacharprime}{\kern0pt}}{\isacharparenright}{\kern0pt}{\isacharparenright}{\kern0pt}}%
}%
\SNIP{Hybrids-Paper-Statements:thm:gml-lam-facts+1-0}{%
\isakeywordONE{thm}\isamarkupfalse%
\ gml{\isacharunderscore}{\kern0pt}lam{\isacharunderscore}{\kern0pt}facts%
\isanewline%
}%
\SNIP{Hybrids-Paper-Statements:thm:gml-lam-facts+1-1}{%
\isa{{\isasymlbrakk}\isaconst{gml{\isacharunderscore}{\kern0pt}pib}\ \isavar{sS}\ \isavar{sEq}\ \isavar{sMem}\ \isavar{sAll}\ \isavar{W}\ \isavar{HS}\ \isavar{ent}\ \isavar{sEmp}\ \isavar{sPair}\ \isavar{sUni}\ \isavar{sPow}\ \isavar{sSep}\ \isavar{sRep}{\isacharsemicolon}{\kern0pt}\ \isaconst{wfcW}\ \isavar{W}\ \isavar{{\isasymDelta}}{\isacharsemicolon}{\kern0pt}\ \isavar{ent}\ \isavar{{\isasymDelta}}\ {\isacharparenleft}{\kern0pt}\isavar{sS}\ \isavar{a}{\isacharparenright}{\kern0pt}{\isacharsemicolon}{\kern0pt}\ \isavar{W}\ \isavar{b}{\isacharsemicolon}{\kern0pt}\ \isavar{W}\ \isavar{t}{\isacharsemicolon}{\kern0pt}\ {\isasymAnd}\isabound{{\isasymDelta}{\isacharprime}{\kern0pt}}\ \isabound{x}{\isachardot}{\kern0pt}\ {\isasymlbrakk}\isaconst{wfcW}\ \isavar{W}\ \isabound{{\isasymDelta}{\isacharprime}{\kern0pt}}{\isacharsemicolon}{\kern0pt}\ {\isasymAnd}\isabound{{\isasymphi}}{\isachardot}{\kern0pt}\ \isavar{ent}\ \isavar{{\isasymDelta}}\ \isabound{{\isasymphi}}\ {\isasymLongrightarrow}\ \isavar{ent}\ \isabound{{\isasymDelta}{\isacharprime}{\kern0pt}}\ \isabound{{\isasymphi}}{\isacharsemicolon}{\kern0pt}\ \isavar{ent}\ \isabound{{\isasymDelta}{\isacharprime}{\kern0pt}}\ {\isacharparenleft}{\kern0pt}\isavar{sS}\ \isabound{x}{\isacharparenright}{\kern0pt}{\isacharsemicolon}{\kern0pt}\ \isavar{ent}\ \isabound{{\isasymDelta}{\isacharprime}{\kern0pt}}\ {\isacharparenleft}{\kern0pt}\isavar{sMem}\ \isabound{x}\ \isavar{a}{\isacharparenright}{\kern0pt}{\isasymrbrakk}\ {\isasymLongrightarrow}\ \isavar{ent}\ \isabound{{\isasymDelta}{\isacharprime}{\kern0pt}}\ {\isacharparenleft}{\kern0pt}\isavar{sS}\ {\isacharparenleft}{\kern0pt}\isaconst{bsub}\ \isabound{x}\ \isavar{b}{\isacharparenright}{\kern0pt}{\isacharparenright}{\kern0pt}{\isacharsemicolon}{\kern0pt}\ {\isasymAnd}\isabound{{\isasymDelta}{\isacharprime}{\kern0pt}}\ \isabound{x}{\isachardot}{\kern0pt}\ {\isasymlbrakk}\isaconst{wfcW}\ \isavar{W}\ \isabound{{\isasymDelta}{\isacharprime}{\kern0pt}}{\isacharsemicolon}{\kern0pt}\ {\isasymAnd}\isabound{{\isasymphi}}{\isachardot}{\kern0pt}\ \isavar{ent}\ \isavar{{\isasymDelta}}\ \isabound{{\isasymphi}}\ {\isasymLongrightarrow}\ \isavar{ent}\ \isabound{{\isasymDelta}{\isacharprime}{\kern0pt}}\ \isabound{{\isasymphi}}{\isacharsemicolon}{\kern0pt}\ \isavar{ent}\ \isabound{{\isasymDelta}{\isacharprime}{\kern0pt}}\ {\isacharparenleft}{\kern0pt}\isavar{sS}\ \isabound{x}{\isacharparenright}{\kern0pt}{\isacharsemicolon}{\kern0pt}\ \isavar{ent}\ \isabound{{\isasymDelta}{\isacharprime}{\kern0pt}}\ {\isacharparenleft}{\kern0pt}\isavar{sMem}\ \isabound{x}\ \isavar{a}{\isacharparenright}{\kern0pt}{\isasymrbrakk}\ {\isasymLongrightarrow}\ \isavar{ent}\ \isabound{{\isasymDelta}{\isacharprime}{\kern0pt}}\ {\isacharparenleft}{\kern0pt}\isavar{sMem}\ {\isacharparenleft}{\kern0pt}\isaconst{bsub}\ \isabound{x}\ \isavar{t}{\isacharparenright}{\kern0pt}\ {\isacharparenleft}{\kern0pt}\isaconst{bsub}\ \isabound{x}\ \isavar{b}{\isacharparenright}{\kern0pt}{\isacharparenright}{\kern0pt}{\isasymrbrakk}\ {\isasymLongrightarrow}\ \isavar{ent}\ \isavar{{\isasymDelta}}\ {\isacharparenleft}{\kern0pt}\isavar{sS}\ {\isacharparenleft}{\kern0pt}\isaconst{gml{\isacharunderscore}{\kern0pt}pib{\isachardot}{\kern0pt}gml{\isacharunderscore}{\kern0pt}lam}\ \isavar{sPair}\ \isavar{sRep}\ \isavar{a}\ \isavar{t}{\isacharparenright}{\kern0pt}{\isacharparenright}{\kern0pt}\isasep\isanewline%
}%
\SNIP{Hybrids-Paper-Statements:thm:gml-lam-facts+1-2}{%
{\isasymlbrakk}\isaconst{gml{\isacharunderscore}{\kern0pt}pib}\ \isavar{sS}\ \isavar{sEq}\ \isavar{sMem}\ \isavar{sAll}\ \isavar{W}\ \isavar{HS}\ \isavar{ent}\ \isavar{sEmp}\ \isavar{sPair}\ \isavar{sUni}\ \isavar{sPow}\ \isavar{sSep}\ \isavar{sRep}{\isacharsemicolon}{\kern0pt}\ \isaconst{wfcW}\ \isavar{W}\ \isavar{{\isasymDelta}}{\isacharsemicolon}{\kern0pt}\ \isavar{ent}\ \isavar{{\isasymDelta}}\ {\isacharparenleft}{\kern0pt}\isavar{sS}\ \isavar{a}{\isacharparenright}{\kern0pt}{\isacharsemicolon}{\kern0pt}\ \isavar{W}\ \isavar{b}{\isacharsemicolon}{\kern0pt}\ \isavar{W}\ \isavar{t}{\isacharsemicolon}{\kern0pt}\ {\isasymAnd}\isabound{{\isasymDelta}{\isacharprime}{\kern0pt}}\ \isabound{x}{\isachardot}{\kern0pt}\ {\isasymlbrakk}\isaconst{wfcW}\ \isavar{W}\ \isabound{{\isasymDelta}{\isacharprime}{\kern0pt}}{\isacharsemicolon}{\kern0pt}\ {\isasymAnd}\isabound{{\isasymphi}}{\isachardot}{\kern0pt}\ \isavar{ent}\ \isavar{{\isasymDelta}}\ \isabound{{\isasymphi}}\ {\isasymLongrightarrow}\ \isavar{ent}\ \isabound{{\isasymDelta}{\isacharprime}{\kern0pt}}\ \isabound{{\isasymphi}}{\isacharsemicolon}{\kern0pt}\ \isavar{ent}\ \isabound{{\isasymDelta}{\isacharprime}{\kern0pt}}\ {\isacharparenleft}{\kern0pt}\isavar{sS}\ \isabound{x}{\isacharparenright}{\kern0pt}{\isacharsemicolon}{\kern0pt}\ \isavar{ent}\ \isabound{{\isasymDelta}{\isacharprime}{\kern0pt}}\ {\isacharparenleft}{\kern0pt}\isavar{sMem}\ \isabound{x}\ \isavar{a}{\isacharparenright}{\kern0pt}{\isasymrbrakk}\ {\isasymLongrightarrow}\ \isavar{ent}\ \isabound{{\isasymDelta}{\isacharprime}{\kern0pt}}\ {\isacharparenleft}{\kern0pt}\isavar{sS}\ {\isacharparenleft}{\kern0pt}\isaconst{bsub}\ \isabound{x}\ \isavar{b}{\isacharparenright}{\kern0pt}{\isacharparenright}{\kern0pt}{\isacharsemicolon}{\kern0pt}\ {\isasymAnd}\isabound{{\isasymDelta}{\isacharprime}{\kern0pt}}\ \isabound{x}{\isachardot}{\kern0pt}\ {\isasymlbrakk}\isaconst{wfcW}\ \isavar{W}\ \isabound{{\isasymDelta}{\isacharprime}{\kern0pt}}{\isacharsemicolon}{\kern0pt}\ {\isasymAnd}\isabound{{\isasymphi}}{\isachardot}{\kern0pt}\ \isavar{ent}\ \isavar{{\isasymDelta}}\ \isabound{{\isasymphi}}\ {\isasymLongrightarrow}\ \isavar{ent}\ \isabound{{\isasymDelta}{\isacharprime}{\kern0pt}}\ \isabound{{\isasymphi}}{\isacharsemicolon}{\kern0pt}\ \isavar{ent}\ \isabound{{\isasymDelta}{\isacharprime}{\kern0pt}}\ {\isacharparenleft}{\kern0pt}\isavar{sS}\ \isabound{x}{\isacharparenright}{\kern0pt}{\isacharsemicolon}{\kern0pt}\ \isavar{ent}\ \isabound{{\isasymDelta}{\isacharprime}{\kern0pt}}\ {\isacharparenleft}{\kern0pt}\isavar{sMem}\ \isabound{x}\ \isavar{a}{\isacharparenright}{\kern0pt}{\isasymrbrakk}\ {\isasymLongrightarrow}\ \isavar{ent}\ \isabound{{\isasymDelta}{\isacharprime}{\kern0pt}}\ {\isacharparenleft}{\kern0pt}\isavar{sMem}\ {\isacharparenleft}{\kern0pt}\isaconst{bsub}\ \isabound{x}\ \isavar{t}{\isacharparenright}{\kern0pt}\ {\isacharparenleft}{\kern0pt}\isaconst{bsub}\ \isabound{x}\ \isavar{b}{\isacharparenright}{\kern0pt}{\isacharparenright}{\kern0pt}{\isacharsemicolon}{\kern0pt}\ \isaconst{wfcW}\ \isavar{W}\ \isavar{{\isasymDelta}{\isacharprime}{\kern0pt}}{\isacharsemicolon}{\kern0pt}\ {\isasymAnd}\isabound{{\isasymphi}}{\isachardot}{\kern0pt}\ \isavar{ent}\ \isavar{{\isasymDelta}}\ \isabound{{\isasymphi}}\ {\isasymLongrightarrow}\ \isavar{ent}\ \isavar{{\isasymDelta}{\isacharprime}{\kern0pt}}\ \isabound{{\isasymphi}}{\isacharsemicolon}{\kern0pt}\ \isavar{ent}\ \isavar{{\isasymDelta}{\isacharprime}{\kern0pt}}\ {\isacharparenleft}{\kern0pt}\isavar{sS}\ \isavar{x}{\isacharparenright}{\kern0pt}{\isacharsemicolon}{\kern0pt}\ \isavar{ent}\ \isavar{{\isasymDelta}{\isacharprime}{\kern0pt}}\ {\isacharparenleft}{\kern0pt}\isavar{sMem}\ \isavar{x}\ \isavar{a}{\isacharparenright}{\kern0pt}{\isasymrbrakk}\ {\isasymLongrightarrow}\ \isavar{ent}\ \isavar{{\isasymDelta}{\isacharprime}{\kern0pt}}\ {\isacharparenleft}{\kern0pt}\isavar{sMem}\ {\isacharparenleft}{\kern0pt}\isaconst{gml{\isacharunderscore}{\kern0pt}pib{\isachardot}{\kern0pt}gml{\isacharunderscore}{\kern0pt}kp}\ \isavar{sPair}\ \isavar{x}\ {\isacharparenleft}{\kern0pt}\isaconst{bsub}\ \isavar{x}\ \isavar{t}{\isacharparenright}{\kern0pt}{\isacharparenright}{\kern0pt}\ {\isacharparenleft}{\kern0pt}\isaconst{gml{\isacharunderscore}{\kern0pt}pib{\isachardot}{\kern0pt}gml{\isacharunderscore}{\kern0pt}lam}\ \isavar{sPair}\ \isavar{sRep}\ \isavar{a}\ \isavar{t}{\isacharparenright}{\kern0pt}{\isacharparenright}{\kern0pt}\isasep\isanewline%
}%
\SNIP{Hybrids-Paper-Statements:thm:gml-lam-facts+1-3}{%
{\isasymlbrakk}\isaconst{gml{\isacharunderscore}{\kern0pt}pib}\ \isavar{sS}\ \isavar{sEq}\ \isavar{sMem}\ \isavar{sAll}\ \isavar{W}\ \isavar{HS}\ \isavar{ent}\ \isavar{sEmp}\ \isavar{sPair}\ \isavar{sUni}\ \isavar{sPow}\ \isavar{sSep}\ \isavar{sRep}{\isacharsemicolon}{\kern0pt}\ \isaconst{wfcW}\ \isavar{W}\ \isavar{{\isasymDelta}}{\isacharsemicolon}{\kern0pt}\ \isavar{ent}\ \isavar{{\isasymDelta}}\ {\isacharparenleft}{\kern0pt}\isavar{sS}\ \isavar{a}{\isacharparenright}{\kern0pt}{\isacharsemicolon}{\kern0pt}\ \isavar{W}\ \isavar{b}{\isacharsemicolon}{\kern0pt}\ \isavar{W}\ \isavar{t}{\isacharsemicolon}{\kern0pt}\ {\isasymAnd}\isabound{{\isasymDelta}{\isacharprime}{\kern0pt}}\ \isabound{x}{\isachardot}{\kern0pt}\ {\isasymlbrakk}\isaconst{wfcW}\ \isavar{W}\ \isabound{{\isasymDelta}{\isacharprime}{\kern0pt}}{\isacharsemicolon}{\kern0pt}\ {\isasymAnd}\isabound{{\isasymphi}}{\isachardot}{\kern0pt}\ \isavar{ent}\ \isavar{{\isasymDelta}}\ \isabound{{\isasymphi}}\ {\isasymLongrightarrow}\ \isavar{ent}\ \isabound{{\isasymDelta}{\isacharprime}{\kern0pt}}\ \isabound{{\isasymphi}}{\isacharsemicolon}{\kern0pt}\ \isavar{ent}\ \isabound{{\isasymDelta}{\isacharprime}{\kern0pt}}\ {\isacharparenleft}{\kern0pt}\isavar{sS}\ \isabound{x}{\isacharparenright}{\kern0pt}{\isacharsemicolon}{\kern0pt}\ \isavar{ent}\ \isabound{{\isasymDelta}{\isacharprime}{\kern0pt}}\ {\isacharparenleft}{\kern0pt}\isavar{sMem}\ \isabound{x}\ \isavar{a}{\isacharparenright}{\kern0pt}{\isasymrbrakk}\ {\isasymLongrightarrow}\ \isavar{ent}\ \isabound{{\isasymDelta}{\isacharprime}{\kern0pt}}\ {\isacharparenleft}{\kern0pt}\isavar{sS}\ {\isacharparenleft}{\kern0pt}\isaconst{bsub}\ \isabound{x}\ \isavar{b}{\isacharparenright}{\kern0pt}{\isacharparenright}{\kern0pt}{\isacharsemicolon}{\kern0pt}\ {\isasymAnd}\isabound{{\isasymDelta}{\isacharprime}{\kern0pt}}\ \isabound{x}{\isachardot}{\kern0pt}\ {\isasymlbrakk}\isaconst{wfcW}\ \isavar{W}\ \isabound{{\isasymDelta}{\isacharprime}{\kern0pt}}{\isacharsemicolon}{\kern0pt}\ {\isasymAnd}\isabound{{\isasymphi}}{\isachardot}{\kern0pt}\ \isavar{ent}\ \isavar{{\isasymDelta}}\ \isabound{{\isasymphi}}\ {\isasymLongrightarrow}\ \isavar{ent}\ \isabound{{\isasymDelta}{\isacharprime}{\kern0pt}}\ \isabound{{\isasymphi}}{\isacharsemicolon}{\kern0pt}\ \isavar{ent}\ \isabound{{\isasymDelta}{\isacharprime}{\kern0pt}}\ {\isacharparenleft}{\kern0pt}\isavar{sS}\ \isabound{x}{\isacharparenright}{\kern0pt}{\isacharsemicolon}{\kern0pt}\ \isavar{ent}\ \isabound{{\isasymDelta}{\isacharprime}{\kern0pt}}\ {\isacharparenleft}{\kern0pt}\isavar{sMem}\ \isabound{x}\ \isavar{a}{\isacharparenright}{\kern0pt}{\isasymrbrakk}\ {\isasymLongrightarrow}\ \isavar{ent}\ \isabound{{\isasymDelta}{\isacharprime}{\kern0pt}}\ {\isacharparenleft}{\kern0pt}\isavar{sMem}\ {\isacharparenleft}{\kern0pt}\isaconst{bsub}\ \isabound{x}\ \isavar{t}{\isacharparenright}{\kern0pt}\ {\isacharparenleft}{\kern0pt}\isaconst{bsub}\ \isabound{x}\ \isavar{b}{\isacharparenright}{\kern0pt}{\isacharparenright}{\kern0pt}{\isasymrbrakk}\ {\isasymLongrightarrow}\ \isavar{ent}\ \isavar{{\isasymDelta}}\ {\isacharparenleft}{\kern0pt}\isaconst{gset{\isacharunderscore}{\kern0pt}ops{\isachardot}{\kern0pt}sSub}\ \isavar{sMem}\ \isavar{sAll}\ {\isacharparenleft}{\kern0pt}\isaconst{gml{\isacharunderscore}{\kern0pt}pib{\isachardot}{\kern0pt}gml{\isacharunderscore}{\kern0pt}lam}\ \isavar{sPair}\ \isavar{sRep}\ \isavar{a}\ \isavar{t}{\isacharparenright}{\kern0pt}\ {\isacharparenleft}{\kern0pt}\isaconst{gml{\isacharunderscore}{\kern0pt}pib{\isachardot}{\kern0pt}gml{\isacharunderscore}{\kern0pt}sig}\ \isavar{sPair}\ \isavar{sUni}\ \isavar{sRep}\ \isavar{a}\ \isavar{b}{\isacharparenright}{\kern0pt}{\isacharparenright}{\kern0pt}\isasep\isanewline%
}%
\SNIP{Hybrids-Paper-Statements:thm:gml-lam-facts+1-4}{%
{\isasymlbrakk}\isaconst{gml{\isacharunderscore}{\kern0pt}pib}\ \isavar{sS}\ \isavar{sEq}\ \isavar{sMem}\ \isavar{sAll}\ \isavar{W}\ \isavar{HS}\ \isavar{ent}\ \isavar{sEmp}\ \isavar{sPair}\ \isavar{sUni}\ \isavar{sPow}\ \isavar{sSep}\ \isavar{sRep}{\isacharsemicolon}{\kern0pt}\ \isaconst{wfcW}\ \isavar{W}\ \isavar{{\isasymDelta}}{\isacharsemicolon}{\kern0pt}\ \isavar{ent}\ \isavar{{\isasymDelta}}\ {\isacharparenleft}{\kern0pt}\isavar{sS}\ \isavar{a}{\isacharparenright}{\kern0pt}{\isacharsemicolon}{\kern0pt}\ \isavar{W}\ \isavar{b}{\isacharsemicolon}{\kern0pt}\ \isavar{W}\ \isavar{t}{\isacharsemicolon}{\kern0pt}\ {\isasymAnd}\isabound{{\isasymDelta}{\isacharprime}{\kern0pt}}\ \isabound{x}{\isachardot}{\kern0pt}\ {\isasymlbrakk}\isaconst{wfcW}\ \isavar{W}\ \isabound{{\isasymDelta}{\isacharprime}{\kern0pt}}{\isacharsemicolon}{\kern0pt}\ {\isasymAnd}\isabound{{\isasymphi}}{\isachardot}{\kern0pt}\ \isavar{ent}\ \isavar{{\isasymDelta}}\ \isabound{{\isasymphi}}\ {\isasymLongrightarrow}\ \isavar{ent}\ \isabound{{\isasymDelta}{\isacharprime}{\kern0pt}}\ \isabound{{\isasymphi}}{\isacharsemicolon}{\kern0pt}\ \isavar{ent}\ \isabound{{\isasymDelta}{\isacharprime}{\kern0pt}}\ {\isacharparenleft}{\kern0pt}\isavar{sS}\ \isabound{x}{\isacharparenright}{\kern0pt}{\isacharsemicolon}{\kern0pt}\ \isavar{ent}\ \isabound{{\isasymDelta}{\isacharprime}{\kern0pt}}\ {\isacharparenleft}{\kern0pt}\isavar{sMem}\ \isabound{x}\ \isavar{a}{\isacharparenright}{\kern0pt}{\isasymrbrakk}\ {\isasymLongrightarrow}\ \isavar{ent}\ \isabound{{\isasymDelta}{\isacharprime}{\kern0pt}}\ {\isacharparenleft}{\kern0pt}\isavar{sS}\ {\isacharparenleft}{\kern0pt}\isaconst{bsub}\ \isabound{x}\ \isavar{b}{\isacharparenright}{\kern0pt}{\isacharparenright}{\kern0pt}{\isacharsemicolon}{\kern0pt}\ {\isasymAnd}\isabound{{\isasymDelta}{\isacharprime}{\kern0pt}}\ \isabound{x}{\isachardot}{\kern0pt}\ {\isasymlbrakk}\isaconst{wfcW}\ \isavar{W}\ \isabound{{\isasymDelta}{\isacharprime}{\kern0pt}}{\isacharsemicolon}{\kern0pt}\ {\isasymAnd}\isabound{{\isasymphi}}{\isachardot}{\kern0pt}\ \isavar{ent}\ \isavar{{\isasymDelta}}\ \isabound{{\isasymphi}}\ {\isasymLongrightarrow}\ \isavar{ent}\ \isabound{{\isasymDelta}{\isacharprime}{\kern0pt}}\ \isabound{{\isasymphi}}{\isacharsemicolon}{\kern0pt}\ \isavar{ent}\ \isabound{{\isasymDelta}{\isacharprime}{\kern0pt}}\ {\isacharparenleft}{\kern0pt}\isavar{sS}\ \isabound{x}{\isacharparenright}{\kern0pt}{\isacharsemicolon}{\kern0pt}\ \isavar{ent}\ \isabound{{\isasymDelta}{\isacharprime}{\kern0pt}}\ {\isacharparenleft}{\kern0pt}\isavar{sMem}\ \isabound{x}\ \isavar{a}{\isacharparenright}{\kern0pt}{\isasymrbrakk}\ {\isasymLongrightarrow}\ \isavar{ent}\ \isabound{{\isasymDelta}{\isacharprime}{\kern0pt}}\ {\isacharparenleft}{\kern0pt}\isavar{sMem}\ {\isacharparenleft}{\kern0pt}\isaconst{bsub}\ \isabound{x}\ \isavar{t}{\isacharparenright}{\kern0pt}\ {\isacharparenleft}{\kern0pt}\isaconst{bsub}\ \isabound{x}\ \isavar{b}{\isacharparenright}{\kern0pt}{\isacharparenright}{\kern0pt}{\isasymrbrakk}\ {\isasymLongrightarrow}\ \isavar{ent}\ \isavar{{\isasymDelta}}\ {\isacharparenleft}{\kern0pt}\isaconst{gml{\isacharunderscore}{\kern0pt}pib{\isachardot}{\kern0pt}gml{\isacharunderscore}{\kern0pt}tot}\ \isavar{sMem}\ \isavar{sAll}\ \isavar{sPair}\ \isavar{sUni}\ \isavar{a}\ {\isacharparenleft}{\kern0pt}\isaconst{gml{\isacharunderscore}{\kern0pt}pib{\isachardot}{\kern0pt}gml{\isacharunderscore}{\kern0pt}lam}\ \isavar{sPair}\ \isavar{sRep}\ \isavar{a}\ \isavar{t}{\isacharparenright}{\kern0pt}{\isacharparenright}{\kern0pt}\isasep\isanewline%
}%
\SNIP{Hybrids-Paper-Statements:thm:gml-lam-facts+1-5}{%
{\isasymlbrakk}\isaconst{gml{\isacharunderscore}{\kern0pt}pib}\ \isavar{sS}\ \isavar{sEq}\ \isavar{sMem}\ \isavar{sAll}\ \isavar{W}\ \isavar{HS}\ \isavar{ent}\ \isavar{sEmp}\ \isavar{sPair}\ \isavar{sUni}\ \isavar{sPow}\ \isavar{sSep}\ \isavar{sRep}{\isacharsemicolon}{\kern0pt}\ \isaconst{wfcW}\ \isavar{W}\ \isavar{{\isasymDelta}}{\isacharsemicolon}{\kern0pt}\ \isavar{ent}\ \isavar{{\isasymDelta}}\ {\isacharparenleft}{\kern0pt}\isavar{sS}\ \isavar{a}{\isacharparenright}{\kern0pt}{\isacharsemicolon}{\kern0pt}\ \isavar{W}\ \isavar{b}{\isacharsemicolon}{\kern0pt}\ \isavar{W}\ \isavar{t}{\isacharsemicolon}{\kern0pt}\ {\isasymAnd}\isabound{{\isasymDelta}{\isacharprime}{\kern0pt}}\ \isabound{x}{\isachardot}{\kern0pt}\ {\isasymlbrakk}\isaconst{wfcW}\ \isavar{W}\ \isabound{{\isasymDelta}{\isacharprime}{\kern0pt}}{\isacharsemicolon}{\kern0pt}\ {\isasymAnd}\isabound{{\isasymphi}}{\isachardot}{\kern0pt}\ \isavar{ent}\ \isavar{{\isasymDelta}}\ \isabound{{\isasymphi}}\ {\isasymLongrightarrow}\ \isavar{ent}\ \isabound{{\isasymDelta}{\isacharprime}{\kern0pt}}\ \isabound{{\isasymphi}}{\isacharsemicolon}{\kern0pt}\ \isavar{ent}\ \isabound{{\isasymDelta}{\isacharprime}{\kern0pt}}\ {\isacharparenleft}{\kern0pt}\isavar{sS}\ \isabound{x}{\isacharparenright}{\kern0pt}{\isacharsemicolon}{\kern0pt}\ \isavar{ent}\ \isabound{{\isasymDelta}{\isacharprime}{\kern0pt}}\ {\isacharparenleft}{\kern0pt}\isavar{sMem}\ \isabound{x}\ \isavar{a}{\isacharparenright}{\kern0pt}{\isasymrbrakk}\ {\isasymLongrightarrow}\ \isavar{ent}\ \isabound{{\isasymDelta}{\isacharprime}{\kern0pt}}\ {\isacharparenleft}{\kern0pt}\isavar{sS}\ {\isacharparenleft}{\kern0pt}\isaconst{bsub}\ \isabound{x}\ \isavar{b}{\isacharparenright}{\kern0pt}{\isacharparenright}{\kern0pt}{\isacharsemicolon}{\kern0pt}\ {\isasymAnd}\isabound{{\isasymDelta}{\isacharprime}{\kern0pt}}\ \isabound{x}{\isachardot}{\kern0pt}\ {\isasymlbrakk}\isaconst{wfcW}\ \isavar{W}\ \isabound{{\isasymDelta}{\isacharprime}{\kern0pt}}{\isacharsemicolon}{\kern0pt}\ {\isasymAnd}\isabound{{\isasymphi}}{\isachardot}{\kern0pt}\ \isavar{ent}\ \isavar{{\isasymDelta}}\ \isabound{{\isasymphi}}\ {\isasymLongrightarrow}\ \isavar{ent}\ \isabound{{\isasymDelta}{\isacharprime}{\kern0pt}}\ \isabound{{\isasymphi}}{\isacharsemicolon}{\kern0pt}\ \isavar{ent}\ \isabound{{\isasymDelta}{\isacharprime}{\kern0pt}}\ {\isacharparenleft}{\kern0pt}\isavar{sS}\ \isabound{x}{\isacharparenright}{\kern0pt}{\isacharsemicolon}{\kern0pt}\ \isavar{ent}\ \isabound{{\isasymDelta}{\isacharprime}{\kern0pt}}\ {\isacharparenleft}{\kern0pt}\isavar{sMem}\ \isabound{x}\ \isavar{a}{\isacharparenright}{\kern0pt}{\isasymrbrakk}\ {\isasymLongrightarrow}\ \isavar{ent}\ \isabound{{\isasymDelta}{\isacharprime}{\kern0pt}}\ {\isacharparenleft}{\kern0pt}\isavar{sMem}\ {\isacharparenleft}{\kern0pt}\isaconst{bsub}\ \isabound{x}\ \isavar{t}{\isacharparenright}{\kern0pt}\ {\isacharparenleft}{\kern0pt}\isaconst{bsub}\ \isabound{x}\ \isavar{b}{\isacharparenright}{\kern0pt}{\isacharparenright}{\kern0pt}{\isasymrbrakk}\ {\isasymLongrightarrow}\ \isavar{ent}\ \isavar{{\isasymDelta}}\ {\isacharparenleft}{\kern0pt}\isaconst{gml{\isacharunderscore}{\kern0pt}pib{\isachardot}{\kern0pt}gml{\isacharunderscore}{\kern0pt}fun}\ \isavar{sEq}\ \isavar{sMem}\ \isavar{sAll}\ \isavar{sPair}\ \isavar{sUni}\ \isavar{a}\ {\isacharparenleft}{\kern0pt}\isaconst{gml{\isacharunderscore}{\kern0pt}pib{\isachardot}{\kern0pt}gml{\isacharunderscore}{\kern0pt}lam}\ \isavar{sPair}\ \isavar{sRep}\ \isavar{a}\ \isavar{t}{\isacharparenright}{\kern0pt}{\isacharparenright}{\kern0pt}}%
}%
\SNIP{Hybrids-Paper-Statements:thm:gml-lam-mem+1-0}{%
\isakeywordONE{thm}\isamarkupfalse%
\ gml{\isacharunderscore}{\kern0pt}lam{\isacharunderscore}{\kern0pt}mem%
\isanewline%
}%
\SNIP{Hybrids-Paper-Statements:thm:gml-lam-mem+1-1}{%
\isa{{\isasymlbrakk}\isaconst{gml{\isacharunderscore}{\kern0pt}pib}\ \isavar{sS}\ \isavar{sEq}\ \isavar{sMem}\ \isavar{sAll}\ \isavar{W}\ \isavar{HS}\ \isavar{ent}\ \isavar{sEmp}\ \isavar{sPair}\ \isavar{sUni}\ \isavar{sPow}\ \isavar{sSep}\ \isavar{sRep}{\isacharsemicolon}{\kern0pt}\ \isaconst{wfcW}\ \isavar{W}\ \isavar{{\isasymDelta}}{\isacharsemicolon}{\kern0pt}\ \isavar{ent}\ \isavar{{\isasymDelta}}\ {\isacharparenleft}{\kern0pt}\isavar{sS}\ \isavar{a}{\isacharparenright}{\kern0pt}{\isacharsemicolon}{\kern0pt}\ \isavar{W}\ \isavar{b}{\isacharsemicolon}{\kern0pt}\ \isavar{W}\ \isavar{t}{\isacharsemicolon}{\kern0pt}\ {\isasymAnd}\isabound{{\isasymDelta}{\isacharprime}{\kern0pt}}\ \isabound{x}{\isachardot}{\kern0pt}\ {\isasymlbrakk}\isaconst{wfcW}\ \isavar{W}\ \isabound{{\isasymDelta}{\isacharprime}{\kern0pt}}{\isacharsemicolon}{\kern0pt}\ {\isasymAnd}\isabound{{\isasymphi}}{\isachardot}{\kern0pt}\ \isavar{ent}\ \isavar{{\isasymDelta}}\ \isabound{{\isasymphi}}\ {\isasymLongrightarrow}\ \isavar{ent}\ \isabound{{\isasymDelta}{\isacharprime}{\kern0pt}}\ \isabound{{\isasymphi}}{\isacharsemicolon}{\kern0pt}\ \isavar{ent}\ \isabound{{\isasymDelta}{\isacharprime}{\kern0pt}}\ {\isacharparenleft}{\kern0pt}\isavar{sS}\ \isabound{x}{\isacharparenright}{\kern0pt}{\isacharsemicolon}{\kern0pt}\ \isavar{ent}\ \isabound{{\isasymDelta}{\isacharprime}{\kern0pt}}\ {\isacharparenleft}{\kern0pt}\isavar{sMem}\ \isabound{x}\ \isavar{a}{\isacharparenright}{\kern0pt}{\isasymrbrakk}\ {\isasymLongrightarrow}\ \isavar{ent}\ \isabound{{\isasymDelta}{\isacharprime}{\kern0pt}}\ {\isacharparenleft}{\kern0pt}\isavar{sS}\ {\isacharparenleft}{\kern0pt}\isaconst{bsub}\ \isabound{x}\ \isavar{b}{\isacharparenright}{\kern0pt}{\isacharparenright}{\kern0pt}{\isacharsemicolon}{\kern0pt}\ {\isasymAnd}\isabound{{\isasymDelta}{\isacharprime}{\kern0pt}}\ \isabound{x}{\isachardot}{\kern0pt}\ {\isasymlbrakk}\isaconst{wfcW}\ \isavar{W}\ \isabound{{\isasymDelta}{\isacharprime}{\kern0pt}}{\isacharsemicolon}{\kern0pt}\ {\isasymAnd}\isabound{{\isasymphi}}{\isachardot}{\kern0pt}\ \isavar{ent}\ \isavar{{\isasymDelta}}\ \isabound{{\isasymphi}}\ {\isasymLongrightarrow}\ \isavar{ent}\ \isabound{{\isasymDelta}{\isacharprime}{\kern0pt}}\ \isabound{{\isasymphi}}{\isacharsemicolon}{\kern0pt}\ \isavar{ent}\ \isabound{{\isasymDelta}{\isacharprime}{\kern0pt}}\ {\isacharparenleft}{\kern0pt}\isavar{sS}\ \isabound{x}{\isacharparenright}{\kern0pt}{\isacharsemicolon}{\kern0pt}\ \isavar{ent}\ \isabound{{\isasymDelta}{\isacharprime}{\kern0pt}}\ {\isacharparenleft}{\kern0pt}\isavar{sMem}\ \isabound{x}\ \isavar{a}{\isacharparenright}{\kern0pt}{\isasymrbrakk}\ {\isasymLongrightarrow}\ \isavar{ent}\ \isabound{{\isasymDelta}{\isacharprime}{\kern0pt}}\ {\isacharparenleft}{\kern0pt}\isavar{sMem}\ {\isacharparenleft}{\kern0pt}\isaconst{bsub}\ \isabound{x}\ \isavar{t}{\isacharparenright}{\kern0pt}\ {\isacharparenleft}{\kern0pt}\isaconst{bsub}\ \isabound{x}\ \isavar{b}{\isacharparenright}{\kern0pt}{\isacharparenright}{\kern0pt}{\isasymrbrakk}\ {\isasymLongrightarrow}\ \isavar{ent}\ \isavar{{\isasymDelta}}\ {\isacharparenleft}{\kern0pt}\isavar{sMem}\ {\isacharparenleft}{\kern0pt}\isaconst{gml{\isacharunderscore}{\kern0pt}pib{\isachardot}{\kern0pt}gml{\isacharunderscore}{\kern0pt}lam}\ \isavar{sPair}\ \isavar{sRep}\ \isavar{a}\ \isavar{t}{\isacharparenright}{\kern0pt}\ {\isacharparenleft}{\kern0pt}\isaconst{gml{\isacharunderscore}{\kern0pt}pib{\isachardot}{\kern0pt}gml{\isacharunderscore}{\kern0pt}pi}\ \isavar{sEq}\ \isavar{sMem}\ \isavar{sAll}\ \isavar{sPair}\ \isavar{sUni}\ \isavar{sPow}\ \isavar{sSep}\ \isavar{sRep}\ \isavar{a}\ \isavar{b}{\isacharparenright}{\kern0pt}{\isacharparenright}{\kern0pt}}%
}%
\SNIP{Hybrids-Paper-Statements:thm:gml-pB-B+1-0}{%
\isakeywordONE{thm}\isamarkupfalse%
\ gml{\isacharunderscore}{\kern0pt}pB{\isacharunderscore}{\kern0pt}B%
\isanewline%
}%
\SNIP{Hybrids-Paper-Statements:thm:gml-pB-B+1-1}{%
\isa{{\isasymlbrakk}\isaconst{gml{\isacharunderscore}{\kern0pt}pib}\ \isavar{sS}\ \isavar{sEq}\ \isavar{sMem}\ \isavar{sAll}\ \isavar{W}\ \isavar{HS}\ \isavar{ent}\ \isavar{sEmp}\ \isavar{sPair}\ \isavar{sUni}\ \isavar{sPow}\ \isavar{sSep}\ \isavar{sRep}{\isacharsemicolon}{\kern0pt}\ \isaconst{wfcW}\ \isavar{W}\ \isavar{{\isasymDelta}}{\isacharsemicolon}{\kern0pt}\ \isavar{ent}\ \isavar{{\isasymDelta}}\ {\isacharparenleft}{\kern0pt}\isavar{sS}\ \isavar{a}{\isacharparenright}{\kern0pt}{\isacharsemicolon}{\kern0pt}\ \isavar{W}\ \isavar{c}{\isacharsemicolon}{\kern0pt}\ {\isasymAnd}\isabound{{\isasymDelta}{\isacharprime}{\kern0pt}}\ \isabound{x}{\isachardot}{\kern0pt}\ {\isasymlbrakk}\isaconst{wfcW}\ \isavar{W}\ \isabound{{\isasymDelta}{\isacharprime}{\kern0pt}}{\isacharsemicolon}{\kern0pt}\ {\isasymAnd}\isabound{{\isasymphi}}{\isachardot}{\kern0pt}\ \isavar{ent}\ \isavar{{\isasymDelta}}\ \isabound{{\isasymphi}}\ {\isasymLongrightarrow}\ \isavar{ent}\ \isabound{{\isasymDelta}{\isacharprime}{\kern0pt}}\ \isabound{{\isasymphi}}{\isacharsemicolon}{\kern0pt}\ \isavar{ent}\ \isabound{{\isasymDelta}{\isacharprime}{\kern0pt}}\ {\isacharparenleft}{\kern0pt}\isavar{sS}\ \isabound{x}{\isacharparenright}{\kern0pt}{\isacharsemicolon}{\kern0pt}\ \isavar{ent}\ \isabound{{\isasymDelta}{\isacharprime}{\kern0pt}}\ {\isacharparenleft}{\kern0pt}\isavar{sMem}\ \isabound{x}\ \isavar{a}{\isacharparenright}{\kern0pt}{\isasymrbrakk}\ {\isasymLongrightarrow}\ \isavar{ent}\ \isabound{{\isasymDelta}{\isacharprime}{\kern0pt}}\ {\isacharparenleft}{\kern0pt}\isaconst{bsub}\ \isabound{x}\ \isavar{c}\ \isactrlbold B{\isacharparenright}{\kern0pt}{\isasymrbrakk}\ {\isasymLongrightarrow}\ \isavar{ent}\ \isavar{{\isasymDelta}}\ {\isacharparenleft}{\kern0pt}\isaconst{gset{\isacharunderscore}{\kern0pt}ops{\isachardot}{\kern0pt}gml{\isacharunderscore}{\kern0pt}pB}\ \isavar{sMem}\ \isavar{sAll}\ \isavar{a}\ \isavar{c}\ \isactrlbold B{\isacharparenright}{\kern0pt}}%
}%
\SNIP{Hybrids-Paper-Statements:thm:gml-pairE+1-0}{%
\isakeywordONE{thm}\isamarkupfalse%
\ gml{\isacharunderscore}{\kern0pt}pairE%
\isanewline%
}%
\SNIP{Hybrids-Paper-Statements:thm:gml-pairE+1-1}{%
\isa{{\isasymlbrakk}\isaconst{gml{\isacharunderscore}{\kern0pt}pib}\ \isavar{sS}\ \isavar{sEq}\ \isavar{sMem}\ \isavar{sAll}\ \isavar{W}\ \isavar{HS}\ \isavar{ent}\ \isavar{sEmp}\ \isavar{sPair}\ \isavar{sUni}\ \isavar{sPow}\ \isavar{sSep}\ \isavar{sRep}{\isacharsemicolon}{\kern0pt}\ \isaconst{wfcW}\ \isavar{W}\ \isavar{{\isasymDelta}}{\isacharsemicolon}{\kern0pt}\ \isavar{ent}\ \isavar{{\isasymDelta}}\ {\isacharparenleft}{\kern0pt}\isavar{sMem}\ \isavar{z}\ {\isacharparenleft}{\kern0pt}\isavar{sPair}\ \isavar{c}\ \isavar{d}{\isacharparenright}{\kern0pt}{\isacharparenright}{\kern0pt}{\isacharsemicolon}{\kern0pt}\ \isavar{ent}\ \isavar{{\isasymDelta}}\ {\isacharparenleft}{\kern0pt}\isavar{sS}\ \isavar{c}{\isacharparenright}{\kern0pt}{\isacharsemicolon}{\kern0pt}\ \isavar{ent}\ \isavar{{\isasymDelta}}\ {\isacharparenleft}{\kern0pt}\isavar{sS}\ \isavar{d}{\isacharparenright}{\kern0pt}{\isacharsemicolon}{\kern0pt}\ {\isasymAnd}\isabound{{\isasymDelta}{\isacharprime}{\kern0pt}}{\isachardot}{\kern0pt}\ {\isasymlbrakk}\isaconst{wfcW}\ \isavar{W}\ \isabound{{\isasymDelta}{\isacharprime}{\kern0pt}}{\isacharsemicolon}{\kern0pt}\ {\isasymAnd}\isabound{{\isasymphi}}{\isachardot}{\kern0pt}\ \isavar{ent}\ \isavar{{\isasymDelta}}\ \isabound{{\isasymphi}}\ {\isasymLongrightarrow}\ \isavar{ent}\ \isabound{{\isasymDelta}{\isacharprime}{\kern0pt}}\ \isabound{{\isasymphi}}{\isacharsemicolon}{\kern0pt}\ \isavar{ent}\ \isabound{{\isasymDelta}{\isacharprime}{\kern0pt}}\ {\isacharparenleft}{\kern0pt}\isavar{sEq}\ \isavar{z}\ \isavar{c}{\isacharparenright}{\kern0pt}{\isasymrbrakk}\ {\isasymLongrightarrow}\ \isavar{ent}\ \isabound{{\isasymDelta}{\isacharprime}{\kern0pt}}\ \isavar{G}{\isacharsemicolon}{\kern0pt}\ {\isasymAnd}\isabound{{\isasymDelta}{\isacharprime}{\kern0pt}}{\isachardot}{\kern0pt}\ {\isasymlbrakk}\isaconst{wfcW}\ \isavar{W}\ \isabound{{\isasymDelta}{\isacharprime}{\kern0pt}}{\isacharsemicolon}{\kern0pt}\ {\isasymAnd}\isabound{{\isasymphi}}{\isachardot}{\kern0pt}\ \isavar{ent}\ \isavar{{\isasymDelta}}\ \isabound{{\isasymphi}}\ {\isasymLongrightarrow}\ \isavar{ent}\ \isabound{{\isasymDelta}{\isacharprime}{\kern0pt}}\ \isabound{{\isasymphi}}{\isacharsemicolon}{\kern0pt}\ \isavar{ent}\ \isabound{{\isasymDelta}{\isacharprime}{\kern0pt}}\ {\isacharparenleft}{\kern0pt}\isavar{sEq}\ \isavar{z}\ \isavar{d}{\isacharparenright}{\kern0pt}{\isasymrbrakk}\ {\isasymLongrightarrow}\ \isavar{ent}\ \isabound{{\isasymDelta}{\isacharprime}{\kern0pt}}\ \isavar{G}{\isasymrbrakk}\ {\isasymLongrightarrow}\ \isavar{ent}\ \isavar{{\isasymDelta}}\ \isavar{G}}%
}%
\SNIP{Hybrids-Paper-Statements:thm:gml-pi-S+1-0}{%
\isakeywordONE{thm}\isamarkupfalse%
\ gml{\isacharunderscore}{\kern0pt}pi{\isacharunderscore}{\kern0pt}S%
\isanewline%
}%
\SNIP{Hybrids-Paper-Statements:thm:gml-pi-S+1-1}{%
\isa{{\isasymlbrakk}\isaconst{gml{\isacharunderscore}{\kern0pt}pib}\ \isavar{sS}\ \isavar{sEq}\ \isavar{sMem}\ \isavar{sAll}\ \isavar{W}\ \isavar{HS}\ \isavar{ent}\ \isavar{sEmp}\ \isavar{sPair}\ \isavar{sUni}\ \isavar{sPow}\ \isavar{sSep}\ \isavar{sRep}{\isacharsemicolon}{\kern0pt}\ \isaconst{wfcW}\ \isavar{W}\ \isavar{{\isasymDelta}}{\isacharsemicolon}{\kern0pt}\ \isavar{ent}\ \isavar{{\isasymDelta}}\ {\isacharparenleft}{\kern0pt}\isavar{sS}\ \isavar{a}{\isacharparenright}{\kern0pt}{\isacharsemicolon}{\kern0pt}\ \isavar{W}\ \isavar{b}{\isacharsemicolon}{\kern0pt}\ {\isasymAnd}\isabound{{\isasymDelta}{\isacharprime}{\kern0pt}}\ \isabound{x}{\isachardot}{\kern0pt}\ {\isasymlbrakk}\isaconst{wfcW}\ \isavar{W}\ \isabound{{\isasymDelta}{\isacharprime}{\kern0pt}}{\isacharsemicolon}{\kern0pt}\ {\isasymAnd}\isabound{{\isasymphi}}{\isachardot}{\kern0pt}\ \isavar{ent}\ \isavar{{\isasymDelta}}\ \isabound{{\isasymphi}}\ {\isasymLongrightarrow}\ \isavar{ent}\ \isabound{{\isasymDelta}{\isacharprime}{\kern0pt}}\ \isabound{{\isasymphi}}{\isacharsemicolon}{\kern0pt}\ \isavar{ent}\ \isabound{{\isasymDelta}{\isacharprime}{\kern0pt}}\ {\isacharparenleft}{\kern0pt}\isavar{sS}\ \isabound{x}{\isacharparenright}{\kern0pt}{\isacharsemicolon}{\kern0pt}\ \isavar{ent}\ \isabound{{\isasymDelta}{\isacharprime}{\kern0pt}}\ {\isacharparenleft}{\kern0pt}\isavar{sMem}\ \isabound{x}\ \isavar{a}{\isacharparenright}{\kern0pt}{\isasymrbrakk}\ {\isasymLongrightarrow}\ \isavar{ent}\ \isabound{{\isasymDelta}{\isacharprime}{\kern0pt}}\ {\isacharparenleft}{\kern0pt}\isavar{sS}\ {\isacharparenleft}{\kern0pt}\isaconst{bsub}\ \isabound{x}\ \isavar{b}{\isacharparenright}{\kern0pt}{\isacharparenright}{\kern0pt}{\isasymrbrakk}\ {\isasymLongrightarrow}\ \isavar{ent}\ \isavar{{\isasymDelta}}\ {\isacharparenleft}{\kern0pt}\isavar{sS}\ {\isacharparenleft}{\kern0pt}\isaconst{gml{\isacharunderscore}{\kern0pt}pib{\isachardot}{\kern0pt}gml{\isacharunderscore}{\kern0pt}pi}\ \isavar{sEq}\ \isavar{sMem}\ \isavar{sAll}\ \isavar{sPair}\ \isavar{sUni}\ \isavar{sPow}\ \isavar{sSep}\ \isavar{sRep}\ \isavar{a}\ \isavar{b}{\isacharparenright}{\kern0pt}{\isacharparenright}{\kern0pt}}%
}%
\SNIP{Hybrids-Paper-Statements:thm:gml-pi-cong+1-0}{%
\isakeywordONE{thm}\isamarkupfalse%
\ gml{\isacharunderscore}{\kern0pt}pi{\isacharunderscore}{\kern0pt}cong%
\isanewline%
}%
\SNIP{Hybrids-Paper-Statements:thm:gml-pi-cong+1-1}{%
\isa{{\isasymlbrakk}\isaconst{gml{\isacharunderscore}{\kern0pt}pib}\ \isavar{sS}\ \isavar{sEq}\ \isavar{sMem}\ \isavar{sAll}\ \isavar{W}\ \isavar{HS}\ \isavar{ent}\ \isavar{sEmp}\ \isavar{sPair}\ \isavar{sUni}\ \isavar{sPow}\ \isavar{sSep}\ \isavar{sRep}{\isacharsemicolon}{\kern0pt}\ \isaconst{wfcW}\ \isavar{W}\ \isavar{{\isasymDelta}}{\isacharsemicolon}{\kern0pt}\ \isavar{ent}\ \isavar{{\isasymDelta}}\ {\isacharparenleft}{\kern0pt}\isavar{sEq}\ \isavar{a}\ \isavar{a{\isacharprime}{\kern0pt}}{\isacharparenright}{\kern0pt}{\isacharsemicolon}{\kern0pt}\ \isavar{W}\ \isavar{b}{\isacharsemicolon}{\kern0pt}\ \isavar{W}\ \isavar{b{\isacharprime}{\kern0pt}}{\isacharsemicolon}{\kern0pt}\ {\isasymAnd}\isabound{{\isasymDelta}{\isacharprime}{\kern0pt}}\ \isabound{x}{\isachardot}{\kern0pt}\ {\isasymlbrakk}\isaconst{wfcW}\ \isavar{W}\ \isabound{{\isasymDelta}{\isacharprime}{\kern0pt}}{\isacharsemicolon}{\kern0pt}\ {\isasymAnd}\isabound{{\isasymphi}}{\isachardot}{\kern0pt}\ \isavar{ent}\ \isavar{{\isasymDelta}}\ \isabound{{\isasymphi}}\ {\isasymLongrightarrow}\ \isavar{ent}\ \isabound{{\isasymDelta}{\isacharprime}{\kern0pt}}\ \isabound{{\isasymphi}}{\isacharsemicolon}{\kern0pt}\ \isavar{ent}\ \isabound{{\isasymDelta}{\isacharprime}{\kern0pt}}\ {\isacharparenleft}{\kern0pt}\isavar{sS}\ \isabound{x}{\isacharparenright}{\kern0pt}{\isacharsemicolon}{\kern0pt}\ \isavar{ent}\ \isabound{{\isasymDelta}{\isacharprime}{\kern0pt}}\ {\isacharparenleft}{\kern0pt}\isavar{sMem}\ \isabound{x}\ \isavar{a}{\isacharparenright}{\kern0pt}{\isasymrbrakk}\ {\isasymLongrightarrow}\ \isavar{ent}\ \isabound{{\isasymDelta}{\isacharprime}{\kern0pt}}\ {\isacharparenleft}{\kern0pt}\isavar{sS}\ {\isacharparenleft}{\kern0pt}\isaconst{bsub}\ \isabound{x}\ \isavar{b}{\isacharparenright}{\kern0pt}{\isacharparenright}{\kern0pt}{\isacharsemicolon}{\kern0pt}\ {\isasymAnd}\isabound{{\isasymDelta}{\isacharprime}{\kern0pt}}\ \isabound{x}{\isachardot}{\kern0pt}\ {\isasymlbrakk}\isaconst{wfcW}\ \isavar{W}\ \isabound{{\isasymDelta}{\isacharprime}{\kern0pt}}{\isacharsemicolon}{\kern0pt}\ {\isasymAnd}\isabound{{\isasymphi}}{\isachardot}{\kern0pt}\ \isavar{ent}\ \isavar{{\isasymDelta}}\ \isabound{{\isasymphi}}\ {\isasymLongrightarrow}\ \isavar{ent}\ \isabound{{\isasymDelta}{\isacharprime}{\kern0pt}}\ \isabound{{\isasymphi}}{\isacharsemicolon}{\kern0pt}\ \isavar{ent}\ \isabound{{\isasymDelta}{\isacharprime}{\kern0pt}}\ {\isacharparenleft}{\kern0pt}\isavar{sS}\ \isabound{x}{\isacharparenright}{\kern0pt}{\isacharsemicolon}{\kern0pt}\ \isavar{ent}\ \isabound{{\isasymDelta}{\isacharprime}{\kern0pt}}\ {\isacharparenleft}{\kern0pt}\isavar{sMem}\ \isabound{x}\ \isavar{a{\isacharprime}{\kern0pt}}{\isacharparenright}{\kern0pt}{\isasymrbrakk}\ {\isasymLongrightarrow}\ \isavar{ent}\ \isabound{{\isasymDelta}{\isacharprime}{\kern0pt}}\ {\isacharparenleft}{\kern0pt}\isavar{sS}\ {\isacharparenleft}{\kern0pt}\isaconst{bsub}\ \isabound{x}\ \isavar{b{\isacharprime}{\kern0pt}}{\isacharparenright}{\kern0pt}{\isacharparenright}{\kern0pt}{\isacharsemicolon}{\kern0pt}\ {\isasymAnd}\isabound{{\isasymDelta}{\isacharprime}{\kern0pt}}\ \isabound{x}{\isachardot}{\kern0pt}\ {\isasymlbrakk}\isaconst{wfcW}\ \isavar{W}\ \isabound{{\isasymDelta}{\isacharprime}{\kern0pt}}{\isacharsemicolon}{\kern0pt}\ {\isasymAnd}\isabound{{\isasymphi}}{\isachardot}{\kern0pt}\ \isavar{ent}\ \isavar{{\isasymDelta}}\ \isabound{{\isasymphi}}\ {\isasymLongrightarrow}\ \isavar{ent}\ \isabound{{\isasymDelta}{\isacharprime}{\kern0pt}}\ \isabound{{\isasymphi}}{\isacharsemicolon}{\kern0pt}\ \isavar{ent}\ \isabound{{\isasymDelta}{\isacharprime}{\kern0pt}}\ {\isacharparenleft}{\kern0pt}\isavar{sS}\ \isabound{x}{\isacharparenright}{\kern0pt}{\isacharsemicolon}{\kern0pt}\ \isavar{ent}\ \isabound{{\isasymDelta}{\isacharprime}{\kern0pt}}\ {\isacharparenleft}{\kern0pt}\isavar{sMem}\ \isabound{x}\ \isavar{a}{\isacharparenright}{\kern0pt}{\isasymrbrakk}\ {\isasymLongrightarrow}\ \isavar{ent}\ \isabound{{\isasymDelta}{\isacharprime}{\kern0pt}}\ {\isacharparenleft}{\kern0pt}\isavar{sEq}\ {\isacharparenleft}{\kern0pt}\isaconst{bsub}\ \isabound{x}\ \isavar{b}{\isacharparenright}{\kern0pt}\ {\isacharparenleft}{\kern0pt}\isaconst{bsub}\ \isabound{x}\ \isavar{b{\isacharprime}{\kern0pt}}{\isacharparenright}{\kern0pt}{\isacharparenright}{\kern0pt}{\isasymrbrakk}\ {\isasymLongrightarrow}\ \isavar{ent}\ \isavar{{\isasymDelta}}\ {\isacharparenleft}{\kern0pt}\isavar{sEq}\ {\isacharparenleft}{\kern0pt}\isaconst{gml{\isacharunderscore}{\kern0pt}pib{\isachardot}{\kern0pt}gml{\isacharunderscore}{\kern0pt}pi}\ \isavar{sEq}\ \isavar{sMem}\ \isavar{sAll}\ \isavar{sPair}\ \isavar{sUni}\ \isavar{sPow}\ \isavar{sSep}\ \isavar{sRep}\ \isavar{a}\ \isavar{b}{\isacharparenright}{\kern0pt}\ {\isacharparenleft}{\kern0pt}\isaconst{gml{\isacharunderscore}{\kern0pt}pib{\isachardot}{\kern0pt}gml{\isacharunderscore}{\kern0pt}pi}\ \isavar{sEq}\ \isavar{sMem}\ \isavar{sAll}\ \isavar{sPair}\ \isavar{sUni}\ \isavar{sPow}\ \isavar{sSep}\ \isavar{sRep}\ \isavar{a{\isacharprime}{\kern0pt}}\ \isavar{b{\isacharprime}{\kern0pt}}{\isacharparenright}{\kern0pt}{\isacharparenright}{\kern0pt}}%
}%
\SNIP{Hybrids-Paper-Statements:thm:gml-pi-memD+1-0}{%
\isakeywordONE{thm}\isamarkupfalse%
\ gml{\isacharunderscore}{\kern0pt}pi{\isacharunderscore}{\kern0pt}memD%
\isanewline%
}%
\SNIP{Hybrids-Paper-Statements:thm:gml-pi-memD+1-1}{%
\isa{{\isasymlbrakk}\isaconst{gml{\isacharunderscore}{\kern0pt}pib}\ \isavar{sS}\ \isavar{sEq}\ \isavar{sMem}\ \isavar{sAll}\ \isavar{W}\ \isavar{HS}\ \isavar{ent}\ \isavar{sEmp}\ \isavar{sPair}\ \isavar{sUni}\ \isavar{sPow}\ \isavar{sSep}\ \isavar{sRep}{\isacharsemicolon}{\kern0pt}\ \isaconst{wfcW}\ \isavar{W}\ \isavar{{\isasymDelta}}{\isacharsemicolon}{\kern0pt}\ \isavar{ent}\ \isavar{{\isasymDelta}}\ {\isacharparenleft}{\kern0pt}\isavar{sS}\ \isavar{a}{\isacharparenright}{\kern0pt}{\isacharsemicolon}{\kern0pt}\ \isavar{W}\ \isavar{b}{\isacharsemicolon}{\kern0pt}\ {\isasymAnd}\isabound{{\isasymDelta}{\isacharprime}{\kern0pt}}\ \isabound{x}{\isachardot}{\kern0pt}\ {\isasymlbrakk}\isaconst{wfcW}\ \isavar{W}\ \isabound{{\isasymDelta}{\isacharprime}{\kern0pt}}{\isacharsemicolon}{\kern0pt}\ {\isasymAnd}\isabound{{\isasymphi}}{\isachardot}{\kern0pt}\ \isavar{ent}\ \isavar{{\isasymDelta}}\ \isabound{{\isasymphi}}\ {\isasymLongrightarrow}\ \isavar{ent}\ \isabound{{\isasymDelta}{\isacharprime}{\kern0pt}}\ \isabound{{\isasymphi}}{\isacharsemicolon}{\kern0pt}\ \isavar{ent}\ \isabound{{\isasymDelta}{\isacharprime}{\kern0pt}}\ {\isacharparenleft}{\kern0pt}\isavar{sS}\ \isabound{x}{\isacharparenright}{\kern0pt}{\isacharsemicolon}{\kern0pt}\ \isavar{ent}\ \isabound{{\isasymDelta}{\isacharprime}{\kern0pt}}\ {\isacharparenleft}{\kern0pt}\isavar{sMem}\ \isabound{x}\ \isavar{a}{\isacharparenright}{\kern0pt}{\isasymrbrakk}\ {\isasymLongrightarrow}\ \isavar{ent}\ \isabound{{\isasymDelta}{\isacharprime}{\kern0pt}}\ {\isacharparenleft}{\kern0pt}\isavar{sS}\ {\isacharparenleft}{\kern0pt}\isaconst{bsub}\ \isabound{x}\ \isavar{b}{\isacharparenright}{\kern0pt}{\isacharparenright}{\kern0pt}{\isacharsemicolon}{\kern0pt}\ \isavar{ent}\ \isavar{{\isasymDelta}}\ {\isacharparenleft}{\kern0pt}\isavar{sMem}\ \isavar{f}\ {\isacharparenleft}{\kern0pt}\isaconst{gml{\isacharunderscore}{\kern0pt}pib{\isachardot}{\kern0pt}gml{\isacharunderscore}{\kern0pt}pi}\ \isavar{sEq}\ \isavar{sMem}\ \isavar{sAll}\ \isavar{sPair}\ \isavar{sUni}\ \isavar{sPow}\ \isavar{sSep}\ \isavar{sRep}\ \isavar{a}\ \isavar{b}{\isacharparenright}{\kern0pt}{\isacharparenright}{\kern0pt}{\isasymrbrakk}\ {\isasymLongrightarrow}\ \isavar{ent}\ \isavar{{\isasymDelta}}\ {\isacharparenleft}{\kern0pt}\isavar{sS}\ \isavar{f}{\isacharparenright}{\kern0pt}\isasep\isanewline%
}%
\SNIP{Hybrids-Paper-Statements:thm:gml-pi-memD+1-2}{%
{\isasymlbrakk}\isaconst{gml{\isacharunderscore}{\kern0pt}pib}\ \isavar{sS}\ \isavar{sEq}\ \isavar{sMem}\ \isavar{sAll}\ \isavar{W}\ \isavar{HS}\ \isavar{ent}\ \isavar{sEmp}\ \isavar{sPair}\ \isavar{sUni}\ \isavar{sPow}\ \isavar{sSep}\ \isavar{sRep}{\isacharsemicolon}{\kern0pt}\ \isaconst{wfcW}\ \isavar{W}\ \isavar{{\isasymDelta}}{\isacharsemicolon}{\kern0pt}\ \isavar{ent}\ \isavar{{\isasymDelta}}\ {\isacharparenleft}{\kern0pt}\isavar{sS}\ \isavar{a}{\isacharparenright}{\kern0pt}{\isacharsemicolon}{\kern0pt}\ \isavar{W}\ \isavar{b}{\isacharsemicolon}{\kern0pt}\ {\isasymAnd}\isabound{{\isasymDelta}{\isacharprime}{\kern0pt}}\ \isabound{x}{\isachardot}{\kern0pt}\ {\isasymlbrakk}\isaconst{wfcW}\ \isavar{W}\ \isabound{{\isasymDelta}{\isacharprime}{\kern0pt}}{\isacharsemicolon}{\kern0pt}\ {\isasymAnd}\isabound{{\isasymphi}}{\isachardot}{\kern0pt}\ \isavar{ent}\ \isavar{{\isasymDelta}}\ \isabound{{\isasymphi}}\ {\isasymLongrightarrow}\ \isavar{ent}\ \isabound{{\isasymDelta}{\isacharprime}{\kern0pt}}\ \isabound{{\isasymphi}}{\isacharsemicolon}{\kern0pt}\ \isavar{ent}\ \isabound{{\isasymDelta}{\isacharprime}{\kern0pt}}\ {\isacharparenleft}{\kern0pt}\isavar{sS}\ \isabound{x}{\isacharparenright}{\kern0pt}{\isacharsemicolon}{\kern0pt}\ \isavar{ent}\ \isabound{{\isasymDelta}{\isacharprime}{\kern0pt}}\ {\isacharparenleft}{\kern0pt}\isavar{sMem}\ \isabound{x}\ \isavar{a}{\isacharparenright}{\kern0pt}{\isasymrbrakk}\ {\isasymLongrightarrow}\ \isavar{ent}\ \isabound{{\isasymDelta}{\isacharprime}{\kern0pt}}\ {\isacharparenleft}{\kern0pt}\isavar{sS}\ {\isacharparenleft}{\kern0pt}\isaconst{bsub}\ \isabound{x}\ \isavar{b}{\isacharparenright}{\kern0pt}{\isacharparenright}{\kern0pt}{\isacharsemicolon}{\kern0pt}\ \isavar{ent}\ \isavar{{\isasymDelta}}\ {\isacharparenleft}{\kern0pt}\isavar{sMem}\ \isavar{f}\ {\isacharparenleft}{\kern0pt}\isaconst{gml{\isacharunderscore}{\kern0pt}pib{\isachardot}{\kern0pt}gml{\isacharunderscore}{\kern0pt}pi}\ \isavar{sEq}\ \isavar{sMem}\ \isavar{sAll}\ \isavar{sPair}\ \isavar{sUni}\ \isavar{sPow}\ \isavar{sSep}\ \isavar{sRep}\ \isavar{a}\ \isavar{b}{\isacharparenright}{\kern0pt}{\isacharparenright}{\kern0pt}{\isasymrbrakk}\ {\isasymLongrightarrow}\ \isavar{ent}\ \isavar{{\isasymDelta}}\ {\isacharparenleft}{\kern0pt}\isaconst{gset{\isacharunderscore}{\kern0pt}ops{\isachardot}{\kern0pt}sSub}\ \isavar{sMem}\ \isavar{sAll}\ \isavar{f}\ {\isacharparenleft}{\kern0pt}\isaconst{gml{\isacharunderscore}{\kern0pt}pib{\isachardot}{\kern0pt}gml{\isacharunderscore}{\kern0pt}sig}\ \isavar{sPair}\ \isavar{sUni}\ \isavar{sRep}\ \isavar{a}\ \isavar{b}{\isacharparenright}{\kern0pt}{\isacharparenright}{\kern0pt}\isasep\isanewline%
}%
\SNIP{Hybrids-Paper-Statements:thm:gml-pi-memD+1-3}{%
{\isasymlbrakk}\isaconst{gml{\isacharunderscore}{\kern0pt}pib}\ \isavar{sS}\ \isavar{sEq}\ \isavar{sMem}\ \isavar{sAll}\ \isavar{W}\ \isavar{HS}\ \isavar{ent}\ \isavar{sEmp}\ \isavar{sPair}\ \isavar{sUni}\ \isavar{sPow}\ \isavar{sSep}\ \isavar{sRep}{\isacharsemicolon}{\kern0pt}\ \isaconst{wfcW}\ \isavar{W}\ \isavar{{\isasymDelta}}{\isacharsemicolon}{\kern0pt}\ \isavar{ent}\ \isavar{{\isasymDelta}}\ {\isacharparenleft}{\kern0pt}\isavar{sS}\ \isavar{a}{\isacharparenright}{\kern0pt}{\isacharsemicolon}{\kern0pt}\ \isavar{W}\ \isavar{b}{\isacharsemicolon}{\kern0pt}\ {\isasymAnd}\isabound{{\isasymDelta}{\isacharprime}{\kern0pt}}\ \isabound{x}{\isachardot}{\kern0pt}\ {\isasymlbrakk}\isaconst{wfcW}\ \isavar{W}\ \isabound{{\isasymDelta}{\isacharprime}{\kern0pt}}{\isacharsemicolon}{\kern0pt}\ {\isasymAnd}\isabound{{\isasymphi}}{\isachardot}{\kern0pt}\ \isavar{ent}\ \isavar{{\isasymDelta}}\ \isabound{{\isasymphi}}\ {\isasymLongrightarrow}\ \isavar{ent}\ \isabound{{\isasymDelta}{\isacharprime}{\kern0pt}}\ \isabound{{\isasymphi}}{\isacharsemicolon}{\kern0pt}\ \isavar{ent}\ \isabound{{\isasymDelta}{\isacharprime}{\kern0pt}}\ {\isacharparenleft}{\kern0pt}\isavar{sS}\ \isabound{x}{\isacharparenright}{\kern0pt}{\isacharsemicolon}{\kern0pt}\ \isavar{ent}\ \isabound{{\isasymDelta}{\isacharprime}{\kern0pt}}\ {\isacharparenleft}{\kern0pt}\isavar{sMem}\ \isabound{x}\ \isavar{a}{\isacharparenright}{\kern0pt}{\isasymrbrakk}\ {\isasymLongrightarrow}\ \isavar{ent}\ \isabound{{\isasymDelta}{\isacharprime}{\kern0pt}}\ {\isacharparenleft}{\kern0pt}\isavar{sS}\ {\isacharparenleft}{\kern0pt}\isaconst{bsub}\ \isabound{x}\ \isavar{b}{\isacharparenright}{\kern0pt}{\isacharparenright}{\kern0pt}{\isacharsemicolon}{\kern0pt}\ \isavar{ent}\ \isavar{{\isasymDelta}}\ {\isacharparenleft}{\kern0pt}\isavar{sMem}\ \isavar{f}\ {\isacharparenleft}{\kern0pt}\isaconst{gml{\isacharunderscore}{\kern0pt}pib{\isachardot}{\kern0pt}gml{\isacharunderscore}{\kern0pt}pi}\ \isavar{sEq}\ \isavar{sMem}\ \isavar{sAll}\ \isavar{sPair}\ \isavar{sUni}\ \isavar{sPow}\ \isavar{sSep}\ \isavar{sRep}\ \isavar{a}\ \isavar{b}{\isacharparenright}{\kern0pt}{\isacharparenright}{\kern0pt}{\isasymrbrakk}\ {\isasymLongrightarrow}\ \isavar{ent}\ \isavar{{\isasymDelta}}\ {\isacharparenleft}{\kern0pt}\isaconst{gml{\isacharunderscore}{\kern0pt}pib{\isachardot}{\kern0pt}gml{\isacharunderscore}{\kern0pt}tot}\ \isavar{sMem}\ \isavar{sAll}\ \isavar{sPair}\ \isavar{sUni}\ \isavar{a}\ \isavar{f}{\isacharparenright}{\kern0pt}\isasep\isanewline%
}%
\SNIP{Hybrids-Paper-Statements:thm:gml-pi-memD+1-4}{%
{\isasymlbrakk}\isaconst{gml{\isacharunderscore}{\kern0pt}pib}\ \isavar{sS}\ \isavar{sEq}\ \isavar{sMem}\ \isavar{sAll}\ \isavar{W}\ \isavar{HS}\ \isavar{ent}\ \isavar{sEmp}\ \isavar{sPair}\ \isavar{sUni}\ \isavar{sPow}\ \isavar{sSep}\ \isavar{sRep}{\isacharsemicolon}{\kern0pt}\ \isaconst{wfcW}\ \isavar{W}\ \isavar{{\isasymDelta}}{\isacharsemicolon}{\kern0pt}\ \isavar{ent}\ \isavar{{\isasymDelta}}\ {\isacharparenleft}{\kern0pt}\isavar{sS}\ \isavar{a}{\isacharparenright}{\kern0pt}{\isacharsemicolon}{\kern0pt}\ \isavar{W}\ \isavar{b}{\isacharsemicolon}{\kern0pt}\ {\isasymAnd}\isabound{{\isasymDelta}{\isacharprime}{\kern0pt}}\ \isabound{x}{\isachardot}{\kern0pt}\ {\isasymlbrakk}\isaconst{wfcW}\ \isavar{W}\ \isabound{{\isasymDelta}{\isacharprime}{\kern0pt}}{\isacharsemicolon}{\kern0pt}\ {\isasymAnd}\isabound{{\isasymphi}}{\isachardot}{\kern0pt}\ \isavar{ent}\ \isavar{{\isasymDelta}}\ \isabound{{\isasymphi}}\ {\isasymLongrightarrow}\ \isavar{ent}\ \isabound{{\isasymDelta}{\isacharprime}{\kern0pt}}\ \isabound{{\isasymphi}}{\isacharsemicolon}{\kern0pt}\ \isavar{ent}\ \isabound{{\isasymDelta}{\isacharprime}{\kern0pt}}\ {\isacharparenleft}{\kern0pt}\isavar{sS}\ \isabound{x}{\isacharparenright}{\kern0pt}{\isacharsemicolon}{\kern0pt}\ \isavar{ent}\ \isabound{{\isasymDelta}{\isacharprime}{\kern0pt}}\ {\isacharparenleft}{\kern0pt}\isavar{sMem}\ \isabound{x}\ \isavar{a}{\isacharparenright}{\kern0pt}{\isasymrbrakk}\ {\isasymLongrightarrow}\ \isavar{ent}\ \isabound{{\isasymDelta}{\isacharprime}{\kern0pt}}\ {\isacharparenleft}{\kern0pt}\isavar{sS}\ {\isacharparenleft}{\kern0pt}\isaconst{bsub}\ \isabound{x}\ \isavar{b}{\isacharparenright}{\kern0pt}{\isacharparenright}{\kern0pt}{\isacharsemicolon}{\kern0pt}\ \isavar{ent}\ \isavar{{\isasymDelta}}\ {\isacharparenleft}{\kern0pt}\isavar{sMem}\ \isavar{f}\ {\isacharparenleft}{\kern0pt}\isaconst{gml{\isacharunderscore}{\kern0pt}pib{\isachardot}{\kern0pt}gml{\isacharunderscore}{\kern0pt}pi}\ \isavar{sEq}\ \isavar{sMem}\ \isavar{sAll}\ \isavar{sPair}\ \isavar{sUni}\ \isavar{sPow}\ \isavar{sSep}\ \isavar{sRep}\ \isavar{a}\ \isavar{b}{\isacharparenright}{\kern0pt}{\isacharparenright}{\kern0pt}{\isasymrbrakk}\ {\isasymLongrightarrow}\ \isavar{ent}\ \isavar{{\isasymDelta}}\ {\isacharparenleft}{\kern0pt}\isaconst{gml{\isacharunderscore}{\kern0pt}pib{\isachardot}{\kern0pt}gml{\isacharunderscore}{\kern0pt}fun}\ \isavar{sEq}\ \isavar{sMem}\ \isavar{sAll}\ \isavar{sPair}\ \isavar{sUni}\ \isavar{a}\ \isavar{f}{\isacharparenright}{\kern0pt}}%
}%
\SNIP{Hybrids-Paper-Statements:thm:gml-pi-transfer+1-0}{%
\isakeywordONE{thm}\isamarkupfalse%
\ gml{\isacharunderscore}{\kern0pt}pi{\isacharunderscore}{\kern0pt}transfer%
\isanewline%
}%
\SNIP{Hybrids-Paper-Statements:thm:gml-pi-transfer+1-1}{%
\isa{{\isasymlbrakk}\isaconst{gml{\isacharunderscore}{\kern0pt}pib}\ \isavar{sS}\ \isavar{sEq}\ \isavar{sMem}\ \isavar{sAll}\ \isavar{W}\ \isavar{HS}\ \isavar{ent}\ \isavar{sEmp}\ \isavar{sPair}\ \isavar{sUni}\ \isavar{sPow}\ \isavar{sSep}\ \isavar{sRep}{\isacharsemicolon}{\kern0pt}\ \isaconst{wfcW}\ \isavar{W}\ \isavar{{\isasymDelta}}{\isacharsemicolon}{\kern0pt}\ \isavar{ent}\ \isavar{{\isasymDelta}}\ {\isacharparenleft}{\kern0pt}\isavar{sEq}\ \isavar{a}\ \isavar{a{\isacharprime}{\kern0pt}}{\isacharparenright}{\kern0pt}{\isacharsemicolon}{\kern0pt}\ \isavar{W}\ \isavar{b}{\isacharsemicolon}{\kern0pt}\ \isavar{W}\ \isavar{b{\isacharprime}{\kern0pt}}{\isacharsemicolon}{\kern0pt}\ {\isasymAnd}\isabound{{\isasymDelta}{\isacharprime}{\kern0pt}}\ \isabound{x}{\isachardot}{\kern0pt}\ {\isasymlbrakk}\isaconst{wfcW}\ \isavar{W}\ \isabound{{\isasymDelta}{\isacharprime}{\kern0pt}}{\isacharsemicolon}{\kern0pt}\ {\isasymAnd}\isabound{{\isasymphi}}{\isachardot}{\kern0pt}\ \isavar{ent}\ \isavar{{\isasymDelta}}\ \isabound{{\isasymphi}}\ {\isasymLongrightarrow}\ \isavar{ent}\ \isabound{{\isasymDelta}{\isacharprime}{\kern0pt}}\ \isabound{{\isasymphi}}{\isacharsemicolon}{\kern0pt}\ \isavar{ent}\ \isabound{{\isasymDelta}{\isacharprime}{\kern0pt}}\ {\isacharparenleft}{\kern0pt}\isavar{sS}\ \isabound{x}{\isacharparenright}{\kern0pt}{\isacharsemicolon}{\kern0pt}\ \isavar{ent}\ \isabound{{\isasymDelta}{\isacharprime}{\kern0pt}}\ {\isacharparenleft}{\kern0pt}\isavar{sMem}\ \isabound{x}\ \isavar{a}{\isacharparenright}{\kern0pt}{\isasymrbrakk}\ {\isasymLongrightarrow}\ \isavar{ent}\ \isabound{{\isasymDelta}{\isacharprime}{\kern0pt}}\ {\isacharparenleft}{\kern0pt}\isavar{sS}\ {\isacharparenleft}{\kern0pt}\isaconst{bsub}\ \isabound{x}\ \isavar{b}{\isacharparenright}{\kern0pt}{\isacharparenright}{\kern0pt}{\isacharsemicolon}{\kern0pt}\ {\isasymAnd}\isabound{{\isasymDelta}{\isacharprime}{\kern0pt}}\ \isabound{x}{\isachardot}{\kern0pt}\ {\isasymlbrakk}\isaconst{wfcW}\ \isavar{W}\ \isabound{{\isasymDelta}{\isacharprime}{\kern0pt}}{\isacharsemicolon}{\kern0pt}\ {\isasymAnd}\isabound{{\isasymphi}}{\isachardot}{\kern0pt}\ \isavar{ent}\ \isavar{{\isasymDelta}}\ \isabound{{\isasymphi}}\ {\isasymLongrightarrow}\ \isavar{ent}\ \isabound{{\isasymDelta}{\isacharprime}{\kern0pt}}\ \isabound{{\isasymphi}}{\isacharsemicolon}{\kern0pt}\ \isavar{ent}\ \isabound{{\isasymDelta}{\isacharprime}{\kern0pt}}\ {\isacharparenleft}{\kern0pt}\isavar{sS}\ \isabound{x}{\isacharparenright}{\kern0pt}{\isacharsemicolon}{\kern0pt}\ \isavar{ent}\ \isabound{{\isasymDelta}{\isacharprime}{\kern0pt}}\ {\isacharparenleft}{\kern0pt}\isavar{sMem}\ \isabound{x}\ \isavar{a{\isacharprime}{\kern0pt}}{\isacharparenright}{\kern0pt}{\isasymrbrakk}\ {\isasymLongrightarrow}\ \isavar{ent}\ \isabound{{\isasymDelta}{\isacharprime}{\kern0pt}}\ {\isacharparenleft}{\kern0pt}\isavar{sS}\ {\isacharparenleft}{\kern0pt}\isaconst{bsub}\ \isabound{x}\ \isavar{b{\isacharprime}{\kern0pt}}{\isacharparenright}{\kern0pt}{\isacharparenright}{\kern0pt}{\isacharsemicolon}{\kern0pt}\ {\isasymAnd}\isabound{{\isasymDelta}{\isacharprime}{\kern0pt}}\ \isabound{x}{\isachardot}{\kern0pt}\ {\isasymlbrakk}\isaconst{wfcW}\ \isavar{W}\ \isabound{{\isasymDelta}{\isacharprime}{\kern0pt}}{\isacharsemicolon}{\kern0pt}\ {\isasymAnd}\isabound{{\isasymphi}}{\isachardot}{\kern0pt}\ \isavar{ent}\ \isavar{{\isasymDelta}}\ \isabound{{\isasymphi}}\ {\isasymLongrightarrow}\ \isavar{ent}\ \isabound{{\isasymDelta}{\isacharprime}{\kern0pt}}\ \isabound{{\isasymphi}}{\isacharsemicolon}{\kern0pt}\ \isavar{ent}\ \isabound{{\isasymDelta}{\isacharprime}{\kern0pt}}\ {\isacharparenleft}{\kern0pt}\isavar{sS}\ \isabound{x}{\isacharparenright}{\kern0pt}{\isacharsemicolon}{\kern0pt}\ \isavar{ent}\ \isabound{{\isasymDelta}{\isacharprime}{\kern0pt}}\ {\isacharparenleft}{\kern0pt}\isavar{sMem}\ \isabound{x}\ \isavar{a}{\isacharparenright}{\kern0pt}{\isasymrbrakk}\ {\isasymLongrightarrow}\ \isavar{ent}\ \isabound{{\isasymDelta}{\isacharprime}{\kern0pt}}\ {\isacharparenleft}{\kern0pt}\isavar{sEq}\ {\isacharparenleft}{\kern0pt}\isaconst{bsub}\ \isabound{x}\ \isavar{b}{\isacharparenright}{\kern0pt}\ {\isacharparenleft}{\kern0pt}\isaconst{bsub}\ \isabound{x}\ \isavar{b{\isacharprime}{\kern0pt}}{\isacharparenright}{\kern0pt}{\isacharparenright}{\kern0pt}{\isacharsemicolon}{\kern0pt}\ \isaconst{wfcW}\ \isavar{W}\ \isavar{{\isasymDelta}{\isadigit{1}}{\isachardot}{\kern0pt}{\isadigit{0}}}{\isacharsemicolon}{\kern0pt}\ {\isasymAnd}\isabound{{\isasymphi}}{\isachardot}{\kern0pt}\ \isavar{ent}\ \isavar{{\isasymDelta}}\ \isabound{{\isasymphi}}\ {\isasymLongrightarrow}\ \isavar{ent}\ \isavar{{\isasymDelta}{\isadigit{1}}{\isachardot}{\kern0pt}{\isadigit{0}}}\ \isabound{{\isasymphi}}{\isacharsemicolon}{\kern0pt}\ \isavar{ent}\ \isavar{{\isasymDelta}{\isadigit{1}}{\isachardot}{\kern0pt}{\isadigit{0}}}\ {\isacharparenleft}{\kern0pt}\isavar{sMem}\ \isavar{f}\ {\isacharparenleft}{\kern0pt}\isaconst{gml{\isacharunderscore}{\kern0pt}pib{\isachardot}{\kern0pt}gml{\isacharunderscore}{\kern0pt}pi}\ \isavar{sEq}\ \isavar{sMem}\ \isavar{sAll}\ \isavar{sPair}\ \isavar{sUni}\ \isavar{sPow}\ \isavar{sSep}\ \isavar{sRep}\ \isavar{a}\ \isavar{b}{\isacharparenright}{\kern0pt}{\isacharparenright}{\kern0pt}{\isasymrbrakk}\ {\isasymLongrightarrow}\ \isavar{ent}\ \isavar{{\isasymDelta}{\isadigit{1}}{\isachardot}{\kern0pt}{\isadigit{0}}}\ {\isacharparenleft}{\kern0pt}\isavar{sMem}\ \isavar{f}\ {\isacharparenleft}{\kern0pt}\isaconst{gml{\isacharunderscore}{\kern0pt}pib{\isachardot}{\kern0pt}gml{\isacharunderscore}{\kern0pt}pi}\ \isavar{sEq}\ \isavar{sMem}\ \isavar{sAll}\ \isavar{sPair}\ \isavar{sUni}\ \isavar{sPow}\ \isavar{sSep}\ \isavar{sRep}\ \isavar{a{\isacharprime}{\kern0pt}}\ \isavar{b{\isacharprime}{\kern0pt}}{\isacharparenright}{\kern0pt}{\isacharparenright}{\kern0pt}}%
}%
\SNIP{Hybrids-Paper-Statements:thm:gtg-A-T+1-0}{%
\isakeywordONE{thm}\isamarkupfalse%
\ gtg{\isacharunderscore}{\kern0pt}A{\isacharunderscore}{\kern0pt}T%
\isanewline%
}%
\SNIP{Hybrids-Paper-Statements:thm:gtg-A-T+1-1}{%
\isa{{\isasymlbrakk}\isaconst{gml{\isacharunderscore}{\kern0pt}pib}\ \isavar{sS}\ \isavar{sEq}\ \isavar{sMem}\ \isavar{sAll}\ \isavar{W}\ \isavar{HS}\ \isavar{ent}\ \isavar{sEmp}\ \isavar{sPair}\ \isavar{sUni}\ \isavar{sPow}\ \isavar{sSep}\ \isavar{sRep}{\isacharsemicolon}{\kern0pt}\ \isaconst{wfcW}\ \isavar{W}\ \isavar{{\isasymGamma}}{\isacharsemicolon}{\kern0pt}\ \isavar{ent}\ \isavar{{\isasymGamma}}\ {\isacharparenleft}{\kern0pt}\isaconst{gset{\isacharunderscore}{\kern0pt}ops{\isachardot}{\kern0pt}gtg{\isacharunderscore}{\kern0pt}A}\ \isavar{sEq}\ \isavar{sMem}\ \isavar{sAll}{\isacharparenright}{\kern0pt}{\isasymrbrakk}\ {\isasymLongrightarrow}\ \isavar{ent}\ \isavar{{\isasymGamma}}\ {\isacharparenleft}{\kern0pt}\isaconst{gset{\isacharunderscore}{\kern0pt}ops{\isachardot}{\kern0pt}gtg{\isacharunderscore}{\kern0pt}T}\ \isavar{sEq}\ \isavar{sMem}\ \isavar{sAll}\ \isavar{k}{\isacharparenright}{\kern0pt}}%
}%
\SNIP{Hybrids-Paper-Statements:thm:gtg-A-rule+1-0}{%
\isakeywordONE{thm}\isamarkupfalse%
\ gtg{\isacharunderscore}{\kern0pt}A{\isacharunderscore}{\kern0pt}rule%
\isanewline%
}%
\SNIP{Hybrids-Paper-Statements:thm:gtg-A-rule+1-1}{%
\isa{{\isasymlbrakk}\isaconst{gml{\isacharunderscore}{\kern0pt}pib}\ \isavar{sS}\ \isavar{sEq}\ \isavar{sMem}\ \isavar{sAll}\ \isavar{W}\ \isavar{HS}\ \isavar{ent}\ \isavar{sEmp}\ \isavar{sPair}\ \isavar{sUni}\ \isavar{sPow}\ \isavar{sSep}\ \isavar{sRep}{\isacharsemicolon}{\kern0pt}\ \isavar{ent}\ \isavar{{\isasymGamma}}\ {\isacharparenleft}{\kern0pt}\isaconst{gset{\isacharunderscore}{\kern0pt}ops{\isachardot}{\kern0pt}gtg{\isacharunderscore}{\kern0pt}A}\ \isavar{sEq}\ \isavar{sMem}\ \isavar{sAll}{\isacharparenright}{\kern0pt}{\isacharsemicolon}{\kern0pt}\ \isavar{ent}\ \isavar{{\isasymGamma}}\ {\isacharparenleft}{\kern0pt}\isavar{sS}\ \isavar{x}{\isacharparenright}{\kern0pt}{\isasymrbrakk}\ {\isasymLongrightarrow}\ \isavar{ent}\ \isavar{{\isasymGamma}}\ {\isacharparenleft}{\kern0pt}\isaconst{gset{\isacharunderscore}{\kern0pt}ops{\isachardot}{\kern0pt}sEx}\ \isavar{sAll}\ {\isacharparenleft}{\kern0pt}\isaconst{gset{\isacharunderscore}{\kern0pt}ops{\isachardot}{\kern0pt}gtg{\isacharunderscore}{\kern0pt}uRfL}\ \isavar{sEq}\ \isavar{sMem}\ \isavar{sAll}\ \isavar{x}{\isacharparenright}{\kern0pt}{\isacharparenright}{\kern0pt}}%
}%
\SNIP{Hybrids-Paper-Statements:thm:gtg-T0-rel-gen+1-0}{%
\isakeywordONE{thm}\isamarkupfalse%
\ gtg{\isacharunderscore}{\kern0pt}T{\isadigit{0}}{\isacharunderscore}{\kern0pt}rel{\isacharunderscore}{\kern0pt}gen%
\isanewline%
}%
\SNIP{Hybrids-Paper-Statements:thm:gtg-T0-rel-gen+1-1}{%
\isa{{\isasymlbrakk}\isaconst{gml{\isacharunderscore}{\kern0pt}pib}\ \isavar{sS}\ \isavar{sEq}\ \isavar{sMem}\ \isavar{sAll}\ \isavar{W}\ \isavar{HS}\ \isavar{ent}\ \isavar{sEmp}\ \isavar{sPair}\ \isavar{sUni}\ \isavar{sPow}\ \isavar{sSep}\ \isavar{sRep}{\isacharsemicolon}{\kern0pt}\ \isaconst{wfcW}\ \isavar{W}\ \isavar{{\isasymGamma}}{\isacharsemicolon}{\kern0pt}\ \isavar{ent}\ \isavar{{\isasymGamma}}\ {\isacharparenleft}{\kern0pt}\isaconst{gset{\isacharunderscore}{\kern0pt}ops{\isachardot}{\kern0pt}gtg{\isacharunderscore}{\kern0pt}T}\ \isavar{sEq}\ \isavar{sMem}\ \isavar{sAll}\ {\isadigit{0}}{\isacharparenright}{\kern0pt}{\isacharsemicolon}{\kern0pt}\ {\isasymAnd}\isabound{{\isasymDelta}}\ \isabound{V}{\isachardot}{\kern0pt}\ {\isasymlbrakk}\isaconst{wfcW}\ \isavar{W}\ \isabound{{\isasymDelta}}{\isacharsemicolon}{\kern0pt}\ \isavar{ent}\ \isabound{{\isasymDelta}}\ {\isacharparenleft}{\kern0pt}\isavar{sS}\ \isabound{V}{\isacharparenright}{\kern0pt}{\isacharsemicolon}{\kern0pt}\ \isavar{ent}\ \isabound{{\isasymDelta}}\ {\isacharparenleft}{\kern0pt}\isaconst{gset{\isacharunderscore}{\kern0pt}ops{\isachardot}{\kern0pt}gml{\isacharunderscore}{\kern0pt}Univ{\isadigit{0}}}\ \isavar{sEq}\ \isavar{sMem}\ \isavar{sAll}\ \isabound{V}{\isacharparenright}{\kern0pt}{\isasymrbrakk}\ {\isasymLongrightarrow}\ \isavar{ent}\ \isabound{{\isasymDelta}}\ {\isacharparenleft}{\kern0pt}\isaconst{gzms}\ {\isacharbrackleft}{\kern0pt}\isabound{V}{\isacharbrackright}{\kern0pt}\ {\isasymdownharpoonleft}\ \isaconst{gset{\isacharunderscore}{\kern0pt}ops{\isachardot}{\kern0pt}gz{\isacharunderscore}{\kern0pt}tr}\ \isavar{sEq}\ \isavar{sMem}\ \isavar{sAll}\ {\isacharparenleft}{\kern0pt}\isaconst{gtg{\isacharunderscore}{\kern0pt}rz}\ {\isadigit{0}}\ \isavar{ax}{\isacharparenright}{\kern0pt}{\isacharparenright}{\kern0pt}{\isasymrbrakk}\ {\isasymLongrightarrow}\ \isavar{ent}\ \isavar{{\isasymGamma}}\ {\isacharparenleft}{\kern0pt}\isaconst{gset{\isacharunderscore}{\kern0pt}ops{\isachardot}{\kern0pt}gz{\isacharunderscore}{\kern0pt}tr}\ \isavar{sEq}\ \isavar{sMem}\ \isavar{sAll}\ {\isacharparenleft}{\kern0pt}\isaconst{gtg{\isacharunderscore}{\kern0pt}cRM{\isadigit{1}}}\ \isavar{ax}{\isacharparenright}{\kern0pt}{\isacharparenright}{\kern0pt}}%
}%
\SNIP{Hybrids-Paper-Statements:thm:gtg-T-mono+1-0}{%
\isakeywordONE{thm}\isamarkupfalse%
\ gtg{\isacharunderscore}{\kern0pt}T{\isacharunderscore}{\kern0pt}mono%
\isanewline%
}%
\SNIP{Hybrids-Paper-Statements:thm:gtg-T-mono+1-1}{%
\isa{{\isasymlbrakk}\isaconst{gml{\isacharunderscore}{\kern0pt}pib}\ \isavar{sS}\ \isavar{sEq}\ \isavar{sMem}\ \isavar{sAll}\ \isavar{W}\ \isavar{HS}\ \isavar{ent}\ \isavar{sEmp}\ \isavar{sPair}\ \isavar{sUni}\ \isavar{sPow}\ \isavar{sSep}\ \isavar{sRep}{\isacharsemicolon}{\kern0pt}\ \isaconst{wfcW}\ \isavar{W}\ \isavar{{\isasymGamma}}{\isacharsemicolon}{\kern0pt}\ \isavar{j}\ {\isasymle}\ \isavar{k}{\isacharsemicolon}{\kern0pt}\ \isavar{ent}\ \isavar{{\isasymGamma}}\ {\isacharparenleft}{\kern0pt}\isaconst{gset{\isacharunderscore}{\kern0pt}ops{\isachardot}{\kern0pt}gtg{\isacharunderscore}{\kern0pt}T}\ \isavar{sEq}\ \isavar{sMem}\ \isavar{sAll}\ \isavar{k}{\isacharparenright}{\kern0pt}{\isasymrbrakk}\ {\isasymLongrightarrow}\ \isavar{ent}\ \isavar{{\isasymGamma}}\ {\isacharparenleft}{\kern0pt}\isaconst{gset{\isacharunderscore}{\kern0pt}ops{\isachardot}{\kern0pt}gtg{\isacharunderscore}{\kern0pt}T}\ \isavar{sEq}\ \isavar{sMem}\ \isavar{sAll}\ \isavar{j}{\isacharparenright}{\kern0pt}}%
}%
\SNIP{Hybrids-Paper-Statements:thm:gml-pidec+1-0}{%
\isakeywordONE{thm}\isamarkupfalse%
\ gml{\isacharunderscore}{\kern0pt}pidec%
\isanewline%
}%
\SNIP{Hybrids-Paper-Statements:thm:gml-pidec+1-1}{%
\isa{{\isasymlbrakk}\isaconst{gml{\isacharunderscore}{\kern0pt}pib}\ \isavar{sS}\ \isavar{sEq}\ \isavar{sMem}\ \isavar{sAll}\ \isavar{W}\ \isavar{HS}\ \isavar{ent}\ \isavar{sEmp}\ \isavar{sPair}\ \isavar{sUni}\ \isavar{sPow}\ \isavar{sSep}\ \isavar{sRep}{\isacharsemicolon}{\kern0pt}\ \isaconst{wfcW}\ \isavar{W}\ \isavar{{\isasymDelta}}{\isacharsemicolon}{\kern0pt}\ \isavar{ent}\ \isavar{{\isasymDelta}}\ {\isacharparenleft}{\kern0pt}\isavar{sS}\ \isavar{a}{\isacharparenright}{\kern0pt}{\isacharsemicolon}{\kern0pt}\ \isavar{ent}\ \isavar{{\isasymDelta}}\ {\isacharparenleft}{\kern0pt}\isavar{sS}\ \isavar{s}{\isacharparenright}{\kern0pt}{\isacharsemicolon}{\kern0pt}\ \isaconst{wfcW}\ \isavar{W}\ \isavar{{\isasymDelta}{\isacharprime}{\kern0pt}}{\isacharsemicolon}{\kern0pt}\ {\isasymAnd}\isabound{{\isasymphi}}{\isachardot}{\kern0pt}\ \isavar{ent}\ \isavar{{\isasymDelta}}\ \isabound{{\isasymphi}}\ {\isasymLongrightarrow}\ \isavar{ent}\ \isavar{{\isasymDelta}{\isacharprime}{\kern0pt}}\ \isabound{{\isasymphi}}{\isacharsemicolon}{\kern0pt}\ \isavar{ent}\ \isavar{{\isasymDelta}{\isacharprime}{\kern0pt}}\ {\isacharparenleft}{\kern0pt}\isavar{sS}\ \isavar{x}{\isacharparenright}{\kern0pt}{\isacharsemicolon}{\kern0pt}\ \isavar{ent}\ \isavar{{\isasymDelta}{\isacharprime}{\kern0pt}}\ {\isacharparenleft}{\kern0pt}\isavar{sMem}\ \isavar{x}\ {\isacharparenleft}{\kern0pt}\isavar{sPow}\ \isavar{s}{\isacharparenright}{\kern0pt}{\isacharparenright}{\kern0pt}{\isasymrbrakk}\ {\isasymLongrightarrow}\ \isavar{ent}\ \isavar{{\isasymDelta}{\isacharprime}{\kern0pt}}\ {\isacharparenleft}{\kern0pt}\isaconst{bsub}\ \isavar{x}\ {\isacharparenleft}{\kern0pt}\isaconst{gml{\isacharunderscore}{\kern0pt}pib{\isachardot}{\kern0pt}gml{\isacharunderscore}{\kern0pt}fn}\ \isavar{sEq}\ \isavar{sMem}\ \isavar{sAll}\ \isavar{sPair}\ \isavar{sUni}\ {\isacharparenleft}{\kern0pt}{\isasymupharpoonleft}\isavar{a}{\isacharparenright}{\kern0pt}\ \isactrlbold v\isactrlsub {\isadigit{0}}{\isacharparenright}{\kern0pt}\ \isactrlbold B{\isacharparenright}{\kern0pt}}%
}%
\SNIP{Hybrids-Paper-Statements:thm:gml-repE+1-0}{%
\isakeywordONE{thm}\isamarkupfalse%
\ gml{\isacharunderscore}{\kern0pt}repE%
\isanewline%
}%
\SNIP{Hybrids-Paper-Statements:thm:gml-repE+1-1}{%
\isa{{\isasymlbrakk}\isaconst{gml{\isacharunderscore}{\kern0pt}pib}\ \isavar{sS}\ \isavar{sEq}\ \isavar{sMem}\ \isavar{sAll}\ \isavar{W}\ \isavar{HS}\ \isavar{ent}\ \isavar{sEmp}\ \isavar{sPair}\ \isavar{sUni}\ \isavar{sPow}\ \isavar{sSep}\ \isavar{sRep}{\isacharsemicolon}{\kern0pt}\ \isaconst{wfcW}\ \isavar{W}\ \isavar{{\isasymDelta}}{\isacharsemicolon}{\kern0pt}\ \isavar{ent}\ \isavar{{\isasymDelta}}\ {\isacharparenleft}{\kern0pt}\isavar{sS}\ \isavar{a}{\isacharparenright}{\kern0pt}{\isacharsemicolon}{\kern0pt}\ \isavar{W}\ \isavar{c}{\isacharsemicolon}{\kern0pt}\ {\isasymAnd}\isabound{{\isasymDelta}{\isacharprime}{\kern0pt}}\ \isabound{x}{\isachardot}{\kern0pt}\ {\isasymlbrakk}\isaconst{wfcW}\ \isavar{W}\ \isabound{{\isasymDelta}{\isacharprime}{\kern0pt}}{\isacharsemicolon}{\kern0pt}\ {\isasymAnd}\isabound{{\isasymphi}}{\isachardot}{\kern0pt}\ \isavar{ent}\ \isavar{{\isasymDelta}}\ \isabound{{\isasymphi}}\ {\isasymLongrightarrow}\ \isavar{ent}\ \isabound{{\isasymDelta}{\isacharprime}{\kern0pt}}\ \isabound{{\isasymphi}}{\isacharsemicolon}{\kern0pt}\ \isavar{ent}\ \isabound{{\isasymDelta}{\isacharprime}{\kern0pt}}\ {\isacharparenleft}{\kern0pt}\isavar{sS}\ \isabound{x}{\isacharparenright}{\kern0pt}{\isacharsemicolon}{\kern0pt}\ \isavar{ent}\ \isabound{{\isasymDelta}{\isacharprime}{\kern0pt}}\ {\isacharparenleft}{\kern0pt}\isavar{sMem}\ \isabound{x}\ \isavar{a}{\isacharparenright}{\kern0pt}{\isasymrbrakk}\ {\isasymLongrightarrow}\ \isavar{ent}\ \isabound{{\isasymDelta}{\isacharprime}{\kern0pt}}\ {\isacharparenleft}{\kern0pt}\isavar{sS}\ {\isacharparenleft}{\kern0pt}\isaconst{bsub}\ \isabound{x}\ \isavar{c}{\isacharparenright}{\kern0pt}{\isacharparenright}{\kern0pt}{\isacharsemicolon}{\kern0pt}\ \isavar{ent}\ \isavar{{\isasymDelta}}\ {\isacharparenleft}{\kern0pt}\isavar{sMem}\ \isavar{z}\ {\isacharparenleft}{\kern0pt}\isavar{sRep}\ \isavar{a}\ {\isacharparenleft}{\kern0pt}\isactrlbold {\isasymlambda}\isavar{c}{\isacharparenright}{\kern0pt}{\isacharparenright}{\kern0pt}{\isacharparenright}{\kern0pt}{\isacharsemicolon}{\kern0pt}\ {\isasymAnd}\isabound{{\isasymDelta}{\isacharprime}{\kern0pt}}\ \isabound{x}{\isachardot}{\kern0pt}\ {\isasymlbrakk}\isaconst{wfcW}\ \isavar{W}\ \isabound{{\isasymDelta}{\isacharprime}{\kern0pt}}{\isacharsemicolon}{\kern0pt}\ {\isasymAnd}\isabound{{\isasymphi}}{\isachardot}{\kern0pt}\ \isavar{ent}\ \isavar{{\isasymDelta}}\ \isabound{{\isasymphi}}\ {\isasymLongrightarrow}\ \isavar{ent}\ \isabound{{\isasymDelta}{\isacharprime}{\kern0pt}}\ \isabound{{\isasymphi}}{\isacharsemicolon}{\kern0pt}\ \isavar{ent}\ \isabound{{\isasymDelta}{\isacharprime}{\kern0pt}}\ {\isacharparenleft}{\kern0pt}\isavar{sS}\ \isabound{x}{\isacharparenright}{\kern0pt}{\isacharsemicolon}{\kern0pt}\ \isavar{ent}\ \isabound{{\isasymDelta}{\isacharprime}{\kern0pt}}\ {\isacharparenleft}{\kern0pt}\isavar{sMem}\ \isabound{x}\ \isavar{a}{\isacharparenright}{\kern0pt}{\isacharsemicolon}{\kern0pt}\ \isavar{ent}\ \isabound{{\isasymDelta}{\isacharprime}{\kern0pt}}\ {\isacharparenleft}{\kern0pt}\isavar{sEq}\ \isavar{z}\ {\isacharparenleft}{\kern0pt}\isaconst{bsub}\ \isabound{x}\ \isavar{c}{\isacharparenright}{\kern0pt}{\isacharparenright}{\kern0pt}{\isasymrbrakk}\ {\isasymLongrightarrow}\ \isavar{ent}\ \isabound{{\isasymDelta}{\isacharprime}{\kern0pt}}\ \isavar{G}{\isasymrbrakk}\ {\isasymLongrightarrow}\ \isavar{ent}\ \isavar{{\isasymDelta}}\ \isavar{G}}%
}%
\SNIP{Hybrids-Paper-Statements:thm:gml-repI+1-0}{%
\isakeywordONE{thm}\isamarkupfalse%
\ gml{\isacharunderscore}{\kern0pt}repI%
\isanewline%
}%
\SNIP{Hybrids-Paper-Statements:thm:gml-repI+1-1}{%
\isa{{\isasymlbrakk}\isaconst{gml{\isacharunderscore}{\kern0pt}pib}\ \isavar{sS}\ \isavar{sEq}\ \isavar{sMem}\ \isavar{sAll}\ \isavar{W}\ \isavar{HS}\ \isavar{ent}\ \isavar{sEmp}\ \isavar{sPair}\ \isavar{sUni}\ \isavar{sPow}\ \isavar{sSep}\ \isavar{sRep}{\isacharsemicolon}{\kern0pt}\ \isaconst{wfcW}\ \isavar{W}\ \isavar{{\isasymDelta}}{\isacharsemicolon}{\kern0pt}\ \isavar{ent}\ \isavar{{\isasymDelta}}\ {\isacharparenleft}{\kern0pt}\isavar{sS}\ \isavar{a}{\isacharparenright}{\kern0pt}{\isacharsemicolon}{\kern0pt}\ \isavar{W}\ \isavar{c}{\isacharsemicolon}{\kern0pt}\ {\isasymAnd}\isabound{{\isasymDelta}{\isacharprime}{\kern0pt}}\ \isabound{x}{\isachardot}{\kern0pt}\ {\isasymlbrakk}\isaconst{wfcW}\ \isavar{W}\ \isabound{{\isasymDelta}{\isacharprime}{\kern0pt}}{\isacharsemicolon}{\kern0pt}\ {\isasymAnd}\isabound{{\isasymphi}}{\isachardot}{\kern0pt}\ \isavar{ent}\ \isavar{{\isasymDelta}}\ \isabound{{\isasymphi}}\ {\isasymLongrightarrow}\ \isavar{ent}\ \isabound{{\isasymDelta}{\isacharprime}{\kern0pt}}\ \isabound{{\isasymphi}}{\isacharsemicolon}{\kern0pt}\ \isavar{ent}\ \isabound{{\isasymDelta}{\isacharprime}{\kern0pt}}\ {\isacharparenleft}{\kern0pt}\isavar{sS}\ \isabound{x}{\isacharparenright}{\kern0pt}{\isacharsemicolon}{\kern0pt}\ \isavar{ent}\ \isabound{{\isasymDelta}{\isacharprime}{\kern0pt}}\ {\isacharparenleft}{\kern0pt}\isavar{sMem}\ \isabound{x}\ \isavar{a}{\isacharparenright}{\kern0pt}{\isasymrbrakk}\ {\isasymLongrightarrow}\ \isavar{ent}\ \isabound{{\isasymDelta}{\isacharprime}{\kern0pt}}\ {\isacharparenleft}{\kern0pt}\isavar{sS}\ {\isacharparenleft}{\kern0pt}\isaconst{bsub}\ \isabound{x}\ \isavar{c}{\isacharparenright}{\kern0pt}{\isacharparenright}{\kern0pt}{\isacharsemicolon}{\kern0pt}\ \isavar{ent}\ \isavar{{\isasymDelta}}\ {\isacharparenleft}{\kern0pt}\isavar{sMem}\ \isavar{y}\ \isavar{a}{\isacharparenright}{\kern0pt}{\isacharsemicolon}{\kern0pt}\ \isavar{ent}\ \isavar{{\isasymDelta}}\ {\isacharparenleft}{\kern0pt}\isavar{sS}\ \isavar{y}{\isacharparenright}{\kern0pt}{\isasymrbrakk}\ {\isasymLongrightarrow}\ \isavar{ent}\ \isavar{{\isasymDelta}}\ {\isacharparenleft}{\kern0pt}\isavar{sMem}\ {\isacharparenleft}{\kern0pt}\isaconst{bsub}\ \isavar{y}\ \isavar{c}{\isacharparenright}{\kern0pt}\ {\isacharparenleft}{\kern0pt}\isavar{sRep}\ \isavar{a}\ {\isacharparenleft}{\kern0pt}\isactrlbold {\isasymlambda}\isavar{c}{\isacharparenright}{\kern0pt}{\isacharparenright}{\kern0pt}{\isacharparenright}{\kern0pt}}%
}%
\SNIP{Hybrids-Paper-Statements:thm:gml-repS+1-0}{%
\isakeywordONE{thm}\isamarkupfalse%
\ gml{\isacharunderscore}{\kern0pt}repS%
\isanewline%
}%
\SNIP{Hybrids-Paper-Statements:thm:gml-repS+1-1}{%
\isa{{\isasymlbrakk}\isaconst{gml{\isacharunderscore}{\kern0pt}pib}\ \isavar{sS}\ \isavar{sEq}\ \isavar{sMem}\ \isavar{sAll}\ \isavar{W}\ \isavar{HS}\ \isavar{ent}\ \isavar{sEmp}\ \isavar{sPair}\ \isavar{sUni}\ \isavar{sPow}\ \isavar{sSep}\ \isavar{sRep}{\isacharsemicolon}{\kern0pt}\ \isaconst{wfcW}\ \isavar{W}\ \isavar{{\isasymDelta}}{\isacharsemicolon}{\kern0pt}\ \isavar{ent}\ \isavar{{\isasymDelta}}\ {\isacharparenleft}{\kern0pt}\isavar{sS}\ \isavar{a}{\isacharparenright}{\kern0pt}{\isacharsemicolon}{\kern0pt}\ \isavar{W}\ \isavar{c}{\isacharsemicolon}{\kern0pt}\ {\isasymAnd}\isabound{{\isasymDelta}{\isacharprime}{\kern0pt}}\ \isabound{x}{\isachardot}{\kern0pt}\ {\isasymlbrakk}\isaconst{wfcW}\ \isavar{W}\ \isabound{{\isasymDelta}{\isacharprime}{\kern0pt}}{\isacharsemicolon}{\kern0pt}\ {\isasymAnd}\isabound{{\isasymphi}}{\isachardot}{\kern0pt}\ \isavar{ent}\ \isavar{{\isasymDelta}}\ \isabound{{\isasymphi}}\ {\isasymLongrightarrow}\ \isavar{ent}\ \isabound{{\isasymDelta}{\isacharprime}{\kern0pt}}\ \isabound{{\isasymphi}}{\isacharsemicolon}{\kern0pt}\ \isavar{ent}\ \isabound{{\isasymDelta}{\isacharprime}{\kern0pt}}\ {\isacharparenleft}{\kern0pt}\isavar{sS}\ \isabound{x}{\isacharparenright}{\kern0pt}{\isacharsemicolon}{\kern0pt}\ \isavar{ent}\ \isabound{{\isasymDelta}{\isacharprime}{\kern0pt}}\ {\isacharparenleft}{\kern0pt}\isavar{sMem}\ \isabound{x}\ \isavar{a}{\isacharparenright}{\kern0pt}{\isasymrbrakk}\ {\isasymLongrightarrow}\ \isavar{ent}\ \isabound{{\isasymDelta}{\isacharprime}{\kern0pt}}\ {\isacharparenleft}{\kern0pt}\isavar{sS}\ {\isacharparenleft}{\kern0pt}\isaconst{bsub}\ \isabound{x}\ \isavar{c}{\isacharparenright}{\kern0pt}{\isacharparenright}{\kern0pt}{\isasymrbrakk}\ {\isasymLongrightarrow}\ \isavar{ent}\ \isavar{{\isasymDelta}}\ {\isacharparenleft}{\kern0pt}\isavar{sS}\ {\isacharparenleft}{\kern0pt}\isavar{sRep}\ \isavar{a}\ {\isacharparenleft}{\kern0pt}\isactrlbold {\isasymlambda}\isavar{c}{\isacharparenright}{\kern0pt}{\isacharparenright}{\kern0pt}{\isacharparenright}{\kern0pt}}%
}%
\SNIP{Hybrids-Paper-Statements:thm:gml-row-S+1-0}{%
\isakeywordONE{thm}\isamarkupfalse%
\ gml{\isacharunderscore}{\kern0pt}row{\isacharunderscore}{\kern0pt}S%
\isanewline%
}%
\SNIP{Hybrids-Paper-Statements:thm:gml-row-S+1-1}{%
\isa{{\isasymlbrakk}\isaconst{gml{\isacharunderscore}{\kern0pt}pib}\ \isavar{sS}\ \isavar{sEq}\ \isavar{sMem}\ \isavar{sAll}\ \isavar{W}\ \isavar{HS}\ \isavar{ent}\ \isavar{sEmp}\ \isavar{sPair}\ \isavar{sUni}\ \isavar{sPow}\ \isavar{sSep}\ \isavar{sRep}{\isacharsemicolon}{\kern0pt}\ \isaconst{wfcW}\ \isavar{W}\ \isavar{{\isasymDelta}}{\isacharsemicolon}{\kern0pt}\ \isavar{ent}\ \isavar{{\isasymDelta}}\ {\isacharparenleft}{\kern0pt}\isavar{sS}\ \isavar{b}{\isacharparenright}{\kern0pt}{\isacharsemicolon}{\kern0pt}\ \isavar{ent}\ \isavar{{\isasymDelta}}\ {\isacharparenleft}{\kern0pt}\isavar{sS}\ \isavar{x}{\isacharparenright}{\kern0pt}{\isasymrbrakk}\ {\isasymLongrightarrow}\ \isavar{ent}\ \isavar{{\isasymDelta}}\ {\isacharparenleft}{\kern0pt}\isavar{sS}\ {\isacharparenleft}{\kern0pt}\isaconst{gml{\isacharunderscore}{\kern0pt}pib{\isachardot}{\kern0pt}gml{\isacharunderscore}{\kern0pt}row}\ \isavar{sPair}\ \isavar{sRep}\ \isavar{b}\ \isavar{x}{\isacharparenright}{\kern0pt}{\isacharparenright}{\kern0pt}}%
}%
\SNIP{Hybrids-Paper-Statements:thm:gml-sepD+1-0}{%
\isakeywordONE{thm}\isamarkupfalse%
\ gml{\isacharunderscore}{\kern0pt}sepD%
\isanewline%
}%
\SNIP{Hybrids-Paper-Statements:thm:gml-sepD+1-1}{%
\isa{{\isasymlbrakk}\isaconst{gml{\isacharunderscore}{\kern0pt}pib}\ \isavar{sS}\ \isavar{sEq}\ \isavar{sMem}\ \isavar{sAll}\ \isavar{W}\ \isavar{HS}\ \isavar{ent}\ \isavar{sEmp}\ \isavar{sPair}\ \isavar{sUni}\ \isavar{sPow}\ \isavar{sSep}\ \isavar{sRep}{\isacharsemicolon}{\kern0pt}\ \isaconst{wfcW}\ \isavar{W}\ \isavar{{\isasymDelta}}{\isacharsemicolon}{\kern0pt}\ \isavar{ent}\ \isavar{{\isasymDelta}}\ {\isacharparenleft}{\kern0pt}\isavar{sS}\ \isavar{a}{\isacharparenright}{\kern0pt}{\isacharsemicolon}{\kern0pt}\ \isavar{W}\ \isavar{c}{\isacharsemicolon}{\kern0pt}\ {\isasymAnd}\isabound{{\isasymDelta}{\isacharprime}{\kern0pt}}\ \isabound{x}{\isachardot}{\kern0pt}\ {\isasymlbrakk}\isaconst{wfcW}\ \isavar{W}\ \isabound{{\isasymDelta}{\isacharprime}{\kern0pt}}{\isacharsemicolon}{\kern0pt}\ {\isasymAnd}\isabound{{\isasymphi}}{\isachardot}{\kern0pt}\ \isavar{ent}\ \isavar{{\isasymDelta}}\ \isabound{{\isasymphi}}\ {\isasymLongrightarrow}\ \isavar{ent}\ \isabound{{\isasymDelta}{\isacharprime}{\kern0pt}}\ \isabound{{\isasymphi}}{\isacharsemicolon}{\kern0pt}\ \isavar{ent}\ \isabound{{\isasymDelta}{\isacharprime}{\kern0pt}}\ {\isacharparenleft}{\kern0pt}\isavar{sS}\ \isabound{x}{\isacharparenright}{\kern0pt}{\isacharsemicolon}{\kern0pt}\ \isavar{ent}\ \isabound{{\isasymDelta}{\isacharprime}{\kern0pt}}\ {\isacharparenleft}{\kern0pt}\isavar{sMem}\ \isabound{x}\ \isavar{a}{\isacharparenright}{\kern0pt}{\isasymrbrakk}\ {\isasymLongrightarrow}\ \isavar{ent}\ \isabound{{\isasymDelta}{\isacharprime}{\kern0pt}}\ {\isacharparenleft}{\kern0pt}\isaconst{bsub}\ \isabound{x}\ \isavar{c}\ \isactrlbold B{\isacharparenright}{\kern0pt}{\isacharsemicolon}{\kern0pt}\ \isavar{ent}\ \isavar{{\isasymDelta}}\ {\isacharparenleft}{\kern0pt}\isavar{sMem}\ \isavar{y}\ {\isacharparenleft}{\kern0pt}\isavar{sSep}\ \isavar{a}\ {\isacharparenleft}{\kern0pt}\isactrlbold {\isasymlambda}\isavar{c}{\isacharparenright}{\kern0pt}{\isacharparenright}{\kern0pt}{\isacharparenright}{\kern0pt}{\isacharsemicolon}{\kern0pt}\ \isavar{ent}\ \isavar{{\isasymDelta}}\ {\isacharparenleft}{\kern0pt}\isavar{sS}\ \isavar{y}{\isacharparenright}{\kern0pt}{\isasymrbrakk}\ {\isasymLongrightarrow}\ \isavar{ent}\ \isavar{{\isasymDelta}}\ {\isacharparenleft}{\kern0pt}\isavar{sMem}\ \isavar{y}\ \isavar{a}{\isacharparenright}{\kern0pt}\isasep\isanewline%
}%
\SNIP{Hybrids-Paper-Statements:thm:gml-sepD+1-2}{%
{\isasymlbrakk}\isaconst{gml{\isacharunderscore}{\kern0pt}pib}\ \isavar{sS}\ \isavar{sEq}\ \isavar{sMem}\ \isavar{sAll}\ \isavar{W}\ \isavar{HS}\ \isavar{ent}\ \isavar{sEmp}\ \isavar{sPair}\ \isavar{sUni}\ \isavar{sPow}\ \isavar{sSep}\ \isavar{sRep}{\isacharsemicolon}{\kern0pt}\ \isaconst{wfcW}\ \isavar{W}\ \isavar{{\isasymDelta}}{\isacharsemicolon}{\kern0pt}\ \isavar{ent}\ \isavar{{\isasymDelta}}\ {\isacharparenleft}{\kern0pt}\isavar{sS}\ \isavar{a}{\isacharparenright}{\kern0pt}{\isacharsemicolon}{\kern0pt}\ \isavar{W}\ \isavar{c}{\isacharsemicolon}{\kern0pt}\ {\isasymAnd}\isabound{{\isasymDelta}{\isacharprime}{\kern0pt}}\ \isabound{x}{\isachardot}{\kern0pt}\ {\isasymlbrakk}\isaconst{wfcW}\ \isavar{W}\ \isabound{{\isasymDelta}{\isacharprime}{\kern0pt}}{\isacharsemicolon}{\kern0pt}\ {\isasymAnd}\isabound{{\isasymphi}}{\isachardot}{\kern0pt}\ \isavar{ent}\ \isavar{{\isasymDelta}}\ \isabound{{\isasymphi}}\ {\isasymLongrightarrow}\ \isavar{ent}\ \isabound{{\isasymDelta}{\isacharprime}{\kern0pt}}\ \isabound{{\isasymphi}}{\isacharsemicolon}{\kern0pt}\ \isavar{ent}\ \isabound{{\isasymDelta}{\isacharprime}{\kern0pt}}\ {\isacharparenleft}{\kern0pt}\isavar{sS}\ \isabound{x}{\isacharparenright}{\kern0pt}{\isacharsemicolon}{\kern0pt}\ \isavar{ent}\ \isabound{{\isasymDelta}{\isacharprime}{\kern0pt}}\ {\isacharparenleft}{\kern0pt}\isavar{sMem}\ \isabound{x}\ \isavar{a}{\isacharparenright}{\kern0pt}{\isasymrbrakk}\ {\isasymLongrightarrow}\ \isavar{ent}\ \isabound{{\isasymDelta}{\isacharprime}{\kern0pt}}\ {\isacharparenleft}{\kern0pt}\isaconst{bsub}\ \isabound{x}\ \isavar{c}\ \isactrlbold B{\isacharparenright}{\kern0pt}{\isacharsemicolon}{\kern0pt}\ \isavar{ent}\ \isavar{{\isasymDelta}}\ {\isacharparenleft}{\kern0pt}\isavar{sMem}\ \isavar{y}\ {\isacharparenleft}{\kern0pt}\isavar{sSep}\ \isavar{a}\ {\isacharparenleft}{\kern0pt}\isactrlbold {\isasymlambda}\isavar{c}{\isacharparenright}{\kern0pt}{\isacharparenright}{\kern0pt}{\isacharparenright}{\kern0pt}{\isacharsemicolon}{\kern0pt}\ \isavar{ent}\ \isavar{{\isasymDelta}}\ {\isacharparenleft}{\kern0pt}\isavar{sS}\ \isavar{y}{\isacharparenright}{\kern0pt}{\isasymrbrakk}\ {\isasymLongrightarrow}\ \isavar{ent}\ \isavar{{\isasymDelta}}\ {\isacharparenleft}{\kern0pt}\isaconst{bsub}\ \isavar{y}\ \isavar{c}{\isacharparenright}{\kern0pt}}%
}%
\SNIP{Hybrids-Paper-Statements:thm:gml-sepI+1-0}{%
\isakeywordONE{thm}\isamarkupfalse%
\ gml{\isacharunderscore}{\kern0pt}sepI%
\isanewline%
}%
\SNIP{Hybrids-Paper-Statements:thm:gml-sepI+1-1}{%
\isa{{\isasymlbrakk}\isaconst{gml{\isacharunderscore}{\kern0pt}pib}\ \isavar{sS}\ \isavar{sEq}\ \isavar{sMem}\ \isavar{sAll}\ \isavar{W}\ \isavar{HS}\ \isavar{ent}\ \isavar{sEmp}\ \isavar{sPair}\ \isavar{sUni}\ \isavar{sPow}\ \isavar{sSep}\ \isavar{sRep}{\isacharsemicolon}{\kern0pt}\ \isaconst{wfcW}\ \isavar{W}\ \isavar{{\isasymDelta}}{\isacharsemicolon}{\kern0pt}\ \isavar{ent}\ \isavar{{\isasymDelta}}\ {\isacharparenleft}{\kern0pt}\isavar{sS}\ \isavar{a}{\isacharparenright}{\kern0pt}{\isacharsemicolon}{\kern0pt}\ \isavar{W}\ \isavar{c}{\isacharsemicolon}{\kern0pt}\ {\isasymAnd}\isabound{{\isasymDelta}{\isacharprime}{\kern0pt}}\ \isabound{x}{\isachardot}{\kern0pt}\ {\isasymlbrakk}\isaconst{wfcW}\ \isavar{W}\ \isabound{{\isasymDelta}{\isacharprime}{\kern0pt}}{\isacharsemicolon}{\kern0pt}\ {\isasymAnd}\isabound{{\isasymphi}}{\isachardot}{\kern0pt}\ \isavar{ent}\ \isavar{{\isasymDelta}}\ \isabound{{\isasymphi}}\ {\isasymLongrightarrow}\ \isavar{ent}\ \isabound{{\isasymDelta}{\isacharprime}{\kern0pt}}\ \isabound{{\isasymphi}}{\isacharsemicolon}{\kern0pt}\ \isavar{ent}\ \isabound{{\isasymDelta}{\isacharprime}{\kern0pt}}\ {\isacharparenleft}{\kern0pt}\isavar{sS}\ \isabound{x}{\isacharparenright}{\kern0pt}{\isacharsemicolon}{\kern0pt}\ \isavar{ent}\ \isabound{{\isasymDelta}{\isacharprime}{\kern0pt}}\ {\isacharparenleft}{\kern0pt}\isavar{sMem}\ \isabound{x}\ \isavar{a}{\isacharparenright}{\kern0pt}{\isasymrbrakk}\ {\isasymLongrightarrow}\ \isavar{ent}\ \isabound{{\isasymDelta}{\isacharprime}{\kern0pt}}\ {\isacharparenleft}{\kern0pt}\isaconst{bsub}\ \isabound{x}\ \isavar{c}\ \isactrlbold B{\isacharparenright}{\kern0pt}{\isacharsemicolon}{\kern0pt}\ \isavar{ent}\ \isavar{{\isasymDelta}}\ {\isacharparenleft}{\kern0pt}\isavar{sMem}\ \isavar{y}\ \isavar{a}{\isacharparenright}{\kern0pt}{\isacharsemicolon}{\kern0pt}\ \isavar{ent}\ \isavar{{\isasymDelta}}\ {\isacharparenleft}{\kern0pt}\isavar{sS}\ \isavar{y}{\isacharparenright}{\kern0pt}{\isacharsemicolon}{\kern0pt}\ \isavar{ent}\ \isavar{{\isasymDelta}}\ {\isacharparenleft}{\kern0pt}\isaconst{bsub}\ \isavar{y}\ \isavar{c}{\isacharparenright}{\kern0pt}{\isasymrbrakk}\ {\isasymLongrightarrow}\ \isavar{ent}\ \isavar{{\isasymDelta}}\ {\isacharparenleft}{\kern0pt}\isavar{sMem}\ \isavar{y}\ {\isacharparenleft}{\kern0pt}\isavar{sSep}\ \isavar{a}\ {\isacharparenleft}{\kern0pt}\isactrlbold {\isasymlambda}\isavar{c}{\isacharparenright}{\kern0pt}{\isacharparenright}{\kern0pt}{\isacharparenright}{\kern0pt}}%
}%
\SNIP{Hybrids-Paper-Statements:thm:gml-sepS+1-0}{%
\isakeywordONE{thm}\isamarkupfalse%
\ gml{\isacharunderscore}{\kern0pt}sepS%
\isanewline%
}%
\SNIP{Hybrids-Paper-Statements:thm:gml-sepS+1-1}{%
\isa{{\isasymlbrakk}\isaconst{gml{\isacharunderscore}{\kern0pt}pib}\ \isavar{sS}\ \isavar{sEq}\ \isavar{sMem}\ \isavar{sAll}\ \isavar{W}\ \isavar{HS}\ \isavar{ent}\ \isavar{sEmp}\ \isavar{sPair}\ \isavar{sUni}\ \isavar{sPow}\ \isavar{sSep}\ \isavar{sRep}{\isacharsemicolon}{\kern0pt}\ \isaconst{wfcW}\ \isavar{W}\ \isavar{{\isasymDelta}}{\isacharsemicolon}{\kern0pt}\ \isavar{ent}\ \isavar{{\isasymDelta}}\ {\isacharparenleft}{\kern0pt}\isavar{sS}\ \isavar{a}{\isacharparenright}{\kern0pt}{\isacharsemicolon}{\kern0pt}\ \isavar{W}\ \isavar{c}{\isacharsemicolon}{\kern0pt}\ {\isasymAnd}\isabound{{\isasymDelta}{\isacharprime}{\kern0pt}}\ \isabound{x}{\isachardot}{\kern0pt}\ {\isasymlbrakk}\isaconst{wfcW}\ \isavar{W}\ \isabound{{\isasymDelta}{\isacharprime}{\kern0pt}}{\isacharsemicolon}{\kern0pt}\ {\isasymAnd}\isabound{{\isasymphi}}{\isachardot}{\kern0pt}\ \isavar{ent}\ \isavar{{\isasymDelta}}\ \isabound{{\isasymphi}}\ {\isasymLongrightarrow}\ \isavar{ent}\ \isabound{{\isasymDelta}{\isacharprime}{\kern0pt}}\ \isabound{{\isasymphi}}{\isacharsemicolon}{\kern0pt}\ \isavar{ent}\ \isabound{{\isasymDelta}{\isacharprime}{\kern0pt}}\ {\isacharparenleft}{\kern0pt}\isavar{sS}\ \isabound{x}{\isacharparenright}{\kern0pt}{\isacharsemicolon}{\kern0pt}\ \isavar{ent}\ \isabound{{\isasymDelta}{\isacharprime}{\kern0pt}}\ {\isacharparenleft}{\kern0pt}\isavar{sMem}\ \isabound{x}\ \isavar{a}{\isacharparenright}{\kern0pt}{\isasymrbrakk}\ {\isasymLongrightarrow}\ \isavar{ent}\ \isabound{{\isasymDelta}{\isacharprime}{\kern0pt}}\ {\isacharparenleft}{\kern0pt}\isaconst{bsub}\ \isabound{x}\ \isavar{c}\ \isactrlbold B{\isacharparenright}{\kern0pt}{\isasymrbrakk}\ {\isasymLongrightarrow}\ \isavar{ent}\ \isavar{{\isasymDelta}}\ {\isacharparenleft}{\kern0pt}\isavar{sS}\ {\isacharparenleft}{\kern0pt}\isavar{sSep}\ \isavar{a}\ {\isacharparenleft}{\kern0pt}\isactrlbold {\isasymlambda}\isavar{c}{\isacharparenright}{\kern0pt}{\isacharparenright}{\kern0pt}{\isacharparenright}{\kern0pt}}%
}%
\SNIP{Hybrids-Paper-Statements:thm:gml-sig-S+1-0}{%
\isakeywordONE{thm}\isamarkupfalse%
\ gml{\isacharunderscore}{\kern0pt}sig{\isacharunderscore}{\kern0pt}S%
\isanewline%
}%
\SNIP{Hybrids-Paper-Statements:thm:gml-sig-S+1-1}{%
\isa{{\isasymlbrakk}\isaconst{gml{\isacharunderscore}{\kern0pt}pib}\ \isavar{sS}\ \isavar{sEq}\ \isavar{sMem}\ \isavar{sAll}\ \isavar{W}\ \isavar{HS}\ \isavar{ent}\ \isavar{sEmp}\ \isavar{sPair}\ \isavar{sUni}\ \isavar{sPow}\ \isavar{sSep}\ \isavar{sRep}{\isacharsemicolon}{\kern0pt}\ \isaconst{wfcW}\ \isavar{W}\ \isavar{{\isasymDelta}}{\isacharsemicolon}{\kern0pt}\ \isavar{ent}\ \isavar{{\isasymDelta}}\ {\isacharparenleft}{\kern0pt}\isavar{sS}\ \isavar{a}{\isacharparenright}{\kern0pt}{\isacharsemicolon}{\kern0pt}\ \isavar{W}\ \isavar{b}{\isacharsemicolon}{\kern0pt}\ {\isasymAnd}\isabound{{\isasymDelta}{\isacharprime}{\kern0pt}}\ \isabound{x}{\isachardot}{\kern0pt}\ {\isasymlbrakk}\isaconst{wfcW}\ \isavar{W}\ \isabound{{\isasymDelta}{\isacharprime}{\kern0pt}}{\isacharsemicolon}{\kern0pt}\ {\isasymAnd}\isabound{{\isasymphi}}{\isachardot}{\kern0pt}\ \isavar{ent}\ \isavar{{\isasymDelta}}\ \isabound{{\isasymphi}}\ {\isasymLongrightarrow}\ \isavar{ent}\ \isabound{{\isasymDelta}{\isacharprime}{\kern0pt}}\ \isabound{{\isasymphi}}{\isacharsemicolon}{\kern0pt}\ \isavar{ent}\ \isabound{{\isasymDelta}{\isacharprime}{\kern0pt}}\ {\isacharparenleft}{\kern0pt}\isavar{sS}\ \isabound{x}{\isacharparenright}{\kern0pt}{\isacharsemicolon}{\kern0pt}\ \isavar{ent}\ \isabound{{\isasymDelta}{\isacharprime}{\kern0pt}}\ {\isacharparenleft}{\kern0pt}\isavar{sMem}\ \isabound{x}\ \isavar{a}{\isacharparenright}{\kern0pt}{\isasymrbrakk}\ {\isasymLongrightarrow}\ \isavar{ent}\ \isabound{{\isasymDelta}{\isacharprime}{\kern0pt}}\ {\isacharparenleft}{\kern0pt}\isavar{sS}\ {\isacharparenleft}{\kern0pt}\isaconst{bsub}\ \isabound{x}\ \isavar{b}{\isacharparenright}{\kern0pt}{\isacharparenright}{\kern0pt}{\isasymrbrakk}\ {\isasymLongrightarrow}\ \isavar{ent}\ \isavar{{\isasymDelta}}\ {\isacharparenleft}{\kern0pt}\isavar{sS}\ {\isacharparenleft}{\kern0pt}\isaconst{gml{\isacharunderscore}{\kern0pt}pib{\isachardot}{\kern0pt}gml{\isacharunderscore}{\kern0pt}sig}\ \isavar{sPair}\ \isavar{sUni}\ \isavar{sRep}\ \isavar{a}\ \isavar{b}{\isacharparenright}{\kern0pt}{\isacharparenright}{\kern0pt}}%
}%
\SNIP{Hybrids-Paper-Statements:thm:gml-sig-memE+1-0}{%
\isakeywordONE{thm}\isamarkupfalse%
\ gml{\isacharunderscore}{\kern0pt}sig{\isacharunderscore}{\kern0pt}memE%
\isanewline%
}%
\SNIP{Hybrids-Paper-Statements:thm:gml-sig-memE+1-1}{%
\isa{{\isasymlbrakk}\isaconst{gml{\isacharunderscore}{\kern0pt}pib}\ \isavar{sS}\ \isavar{sEq}\ \isavar{sMem}\ \isavar{sAll}\ \isavar{W}\ \isavar{HS}\ \isavar{ent}\ \isavar{sEmp}\ \isavar{sPair}\ \isavar{sUni}\ \isavar{sPow}\ \isavar{sSep}\ \isavar{sRep}{\isacharsemicolon}{\kern0pt}\ \isaconst{wfcW}\ \isavar{W}\ \isavar{{\isasymDelta}}{\isacharsemicolon}{\kern0pt}\ \isavar{ent}\ \isavar{{\isasymDelta}}\ {\isacharparenleft}{\kern0pt}\isavar{sS}\ \isavar{a}{\isacharparenright}{\kern0pt}{\isacharsemicolon}{\kern0pt}\ \isavar{W}\ \isavar{b}{\isacharsemicolon}{\kern0pt}\ {\isasymAnd}\isabound{{\isasymDelta}{\isacharprime}{\kern0pt}}\ \isabound{x}{\isachardot}{\kern0pt}\ {\isasymlbrakk}\isaconst{wfcW}\ \isavar{W}\ \isabound{{\isasymDelta}{\isacharprime}{\kern0pt}}{\isacharsemicolon}{\kern0pt}\ {\isasymAnd}\isabound{{\isasymphi}}{\isachardot}{\kern0pt}\ \isavar{ent}\ \isavar{{\isasymDelta}}\ \isabound{{\isasymphi}}\ {\isasymLongrightarrow}\ \isavar{ent}\ \isabound{{\isasymDelta}{\isacharprime}{\kern0pt}}\ \isabound{{\isasymphi}}{\isacharsemicolon}{\kern0pt}\ \isavar{ent}\ \isabound{{\isasymDelta}{\isacharprime}{\kern0pt}}\ {\isacharparenleft}{\kern0pt}\isavar{sS}\ \isabound{x}{\isacharparenright}{\kern0pt}{\isacharsemicolon}{\kern0pt}\ \isavar{ent}\ \isabound{{\isasymDelta}{\isacharprime}{\kern0pt}}\ {\isacharparenleft}{\kern0pt}\isavar{sMem}\ \isabound{x}\ \isavar{a}{\isacharparenright}{\kern0pt}{\isasymrbrakk}\ {\isasymLongrightarrow}\ \isavar{ent}\ \isabound{{\isasymDelta}{\isacharprime}{\kern0pt}}\ {\isacharparenleft}{\kern0pt}\isavar{sS}\ {\isacharparenleft}{\kern0pt}\isaconst{bsub}\ \isabound{x}\ \isavar{b}{\isacharparenright}{\kern0pt}{\isacharparenright}{\kern0pt}{\isacharsemicolon}{\kern0pt}\ \isavar{ent}\ \isavar{{\isasymDelta}}\ {\isacharparenleft}{\kern0pt}\isavar{sMem}\ \isavar{p}\ {\isacharparenleft}{\kern0pt}\isaconst{gml{\isacharunderscore}{\kern0pt}pib{\isachardot}{\kern0pt}gml{\isacharunderscore}{\kern0pt}sig}\ \isavar{sPair}\ \isavar{sUni}\ \isavar{sRep}\ \isavar{a}\ \isavar{b}{\isacharparenright}{\kern0pt}{\isacharparenright}{\kern0pt}{\isacharsemicolon}{\kern0pt}\ {\isasymAnd}\isabound{{\isasymDelta}{\isacharprime}{\kern0pt}}\ \isabound{x}\ \isabound{y}{\isachardot}{\kern0pt}\ {\isasymlbrakk}\isaconst{wfcW}\ \isavar{W}\ \isabound{{\isasymDelta}{\isacharprime}{\kern0pt}}{\isacharsemicolon}{\kern0pt}\ {\isasymAnd}\isabound{{\isasymphi}}{\isachardot}{\kern0pt}\ \isavar{ent}\ \isavar{{\isasymDelta}}\ \isabound{{\isasymphi}}\ {\isasymLongrightarrow}\ \isavar{ent}\ \isabound{{\isasymDelta}{\isacharprime}{\kern0pt}}\ \isabound{{\isasymphi}}{\isacharsemicolon}{\kern0pt}\ \isavar{ent}\ \isabound{{\isasymDelta}{\isacharprime}{\kern0pt}}\ {\isacharparenleft}{\kern0pt}\isavar{sS}\ \isabound{x}{\isacharparenright}{\kern0pt}{\isacharsemicolon}{\kern0pt}\ \isavar{ent}\ \isabound{{\isasymDelta}{\isacharprime}{\kern0pt}}\ {\isacharparenleft}{\kern0pt}\isavar{sMem}\ \isabound{x}\ \isavar{a}{\isacharparenright}{\kern0pt}{\isacharsemicolon}{\kern0pt}\ \isavar{ent}\ \isabound{{\isasymDelta}{\isacharprime}{\kern0pt}}\ {\isacharparenleft}{\kern0pt}\isavar{sS}\ \isabound{y}{\isacharparenright}{\kern0pt}{\isacharsemicolon}{\kern0pt}\ \isavar{ent}\ \isabound{{\isasymDelta}{\isacharprime}{\kern0pt}}\ {\isacharparenleft}{\kern0pt}\isavar{sMem}\ \isabound{y}\ {\isacharparenleft}{\kern0pt}\isaconst{bsub}\ \isabound{x}\ \isavar{b}{\isacharparenright}{\kern0pt}{\isacharparenright}{\kern0pt}{\isacharsemicolon}{\kern0pt}\ \isavar{ent}\ \isabound{{\isasymDelta}{\isacharprime}{\kern0pt}}\ {\isacharparenleft}{\kern0pt}\isavar{sEq}\ \isavar{p}\ {\isacharparenleft}{\kern0pt}\isaconst{gml{\isacharunderscore}{\kern0pt}pib{\isachardot}{\kern0pt}gml{\isacharunderscore}{\kern0pt}kp}\ \isavar{sPair}\ \isabound{x}\ \isabound{y}{\isacharparenright}{\kern0pt}{\isacharparenright}{\kern0pt}{\isasymrbrakk}\ {\isasymLongrightarrow}\ \isavar{ent}\ \isabound{{\isasymDelta}{\isacharprime}{\kern0pt}}\ \isavar{G}{\isasymrbrakk}\ {\isasymLongrightarrow}\ \isavar{ent}\ \isavar{{\isasymDelta}}\ \isavar{G}}%
}%
\SNIP{Hybrids-Paper-Statements:thm:gml-sig-memI+1-0}{%
\isakeywordONE{thm}\isamarkupfalse%
\ gml{\isacharunderscore}{\kern0pt}sig{\isacharunderscore}{\kern0pt}memI%
\isanewline%
}%
\SNIP{Hybrids-Paper-Statements:thm:gml-sig-memI+1-1}{%
\isa{{\isasymlbrakk}\isaconst{gml{\isacharunderscore}{\kern0pt}pib}\ \isavar{sS}\ \isavar{sEq}\ \isavar{sMem}\ \isavar{sAll}\ \isavar{W}\ \isavar{HS}\ \isavar{ent}\ \isavar{sEmp}\ \isavar{sPair}\ \isavar{sUni}\ \isavar{sPow}\ \isavar{sSep}\ \isavar{sRep}{\isacharsemicolon}{\kern0pt}\ \isaconst{wfcW}\ \isavar{W}\ \isavar{{\isasymDelta}}{\isacharsemicolon}{\kern0pt}\ \isavar{ent}\ \isavar{{\isasymDelta}}\ {\isacharparenleft}{\kern0pt}\isavar{sS}\ \isavar{a}{\isacharparenright}{\kern0pt}{\isacharsemicolon}{\kern0pt}\ \isavar{W}\ \isavar{b}{\isacharsemicolon}{\kern0pt}\ {\isasymAnd}\isabound{{\isasymDelta}{\isacharprime}{\kern0pt}}\ \isabound{x}{\isachardot}{\kern0pt}\ {\isasymlbrakk}\isaconst{wfcW}\ \isavar{W}\ \isabound{{\isasymDelta}{\isacharprime}{\kern0pt}}{\isacharsemicolon}{\kern0pt}\ {\isasymAnd}\isabound{{\isasymphi}}{\isachardot}{\kern0pt}\ \isavar{ent}\ \isavar{{\isasymDelta}}\ \isabound{{\isasymphi}}\ {\isasymLongrightarrow}\ \isavar{ent}\ \isabound{{\isasymDelta}{\isacharprime}{\kern0pt}}\ \isabound{{\isasymphi}}{\isacharsemicolon}{\kern0pt}\ \isavar{ent}\ \isabound{{\isasymDelta}{\isacharprime}{\kern0pt}}\ {\isacharparenleft}{\kern0pt}\isavar{sS}\ \isabound{x}{\isacharparenright}{\kern0pt}{\isacharsemicolon}{\kern0pt}\ \isavar{ent}\ \isabound{{\isasymDelta}{\isacharprime}{\kern0pt}}\ {\isacharparenleft}{\kern0pt}\isavar{sMem}\ \isabound{x}\ \isavar{a}{\isacharparenright}{\kern0pt}{\isasymrbrakk}\ {\isasymLongrightarrow}\ \isavar{ent}\ \isabound{{\isasymDelta}{\isacharprime}{\kern0pt}}\ {\isacharparenleft}{\kern0pt}\isavar{sS}\ {\isacharparenleft}{\kern0pt}\isaconst{bsub}\ \isabound{x}\ \isavar{b}{\isacharparenright}{\kern0pt}{\isacharparenright}{\kern0pt}{\isacharsemicolon}{\kern0pt}\ \isavar{ent}\ \isavar{{\isasymDelta}}\ {\isacharparenleft}{\kern0pt}\isavar{sMem}\ \isavar{x}\ \isavar{a}{\isacharparenright}{\kern0pt}{\isacharsemicolon}{\kern0pt}\ \isavar{ent}\ \isavar{{\isasymDelta}}\ {\isacharparenleft}{\kern0pt}\isavar{sS}\ \isavar{x}{\isacharparenright}{\kern0pt}{\isacharsemicolon}{\kern0pt}\ \isavar{ent}\ \isavar{{\isasymDelta}}\ {\isacharparenleft}{\kern0pt}\isavar{sMem}\ \isavar{y}\ {\isacharparenleft}{\kern0pt}\isaconst{bsub}\ \isavar{x}\ \isavar{b}{\isacharparenright}{\kern0pt}{\isacharparenright}{\kern0pt}{\isasymrbrakk}\ {\isasymLongrightarrow}\ \isavar{ent}\ \isavar{{\isasymDelta}}\ {\isacharparenleft}{\kern0pt}\isavar{sMem}\ {\isacharparenleft}{\kern0pt}\isaconst{gml{\isacharunderscore}{\kern0pt}pib{\isachardot}{\kern0pt}gml{\isacharunderscore}{\kern0pt}kp}\ \isavar{sPair}\ \isavar{x}\ \isavar{y}{\isacharparenright}{\kern0pt}\ {\isacharparenleft}{\kern0pt}\isaconst{gml{\isacharunderscore}{\kern0pt}pib{\isachardot}{\kern0pt}gml{\isacharunderscore}{\kern0pt}sig}\ \isavar{sPair}\ \isavar{sUni}\ \isavar{sRep}\ \isavar{a}\ \isavar{b}{\isacharparenright}{\kern0pt}{\isacharparenright}{\kern0pt}}%
}%
\SNIP{Hybrids-Paper-Statements:thm:gml-sng+1-0}{%
\isakeywordONE{thm}\isamarkupfalse%
\ gml{\isacharunderscore}{\kern0pt}sng%
\isanewline%
}%
\SNIP{Hybrids-Paper-Statements:thm:gml-sng+1-1}{%
\isa{{\isasymlbrakk}\isaconst{gml{\isacharunderscore}{\kern0pt}pib}\ \isavar{sS}\ \isavar{sEq}\ \isavar{sMem}\ \isavar{sAll}\ \isavar{W}\ \isavar{HS}\ \isavar{ent}\ \isavar{sEmp}\ \isavar{sPair}\ \isavar{sUni}\ \isavar{sPow}\ \isavar{sSep}\ \isavar{sRep}{\isacharsemicolon}{\kern0pt}\ \isaconst{wfcW}\ \isavar{W}\ \isavar{{\isasymDelta}}{\isacharsemicolon}{\kern0pt}\ \isavar{ent}\ \isavar{{\isasymDelta}}\ {\isacharparenleft}{\kern0pt}\isavar{sEq}\ {\isacharparenleft}{\kern0pt}\isavar{sPair}\ \isavar{x}\ \isavar{x}{\isacharparenright}{\kern0pt}\ {\isacharparenleft}{\kern0pt}\isavar{sPair}\ \isavar{u}\ \isavar{v}{\isacharparenright}{\kern0pt}{\isacharparenright}{\kern0pt}{\isacharsemicolon}{\kern0pt}\ \isavar{ent}\ \isavar{{\isasymDelta}}\ {\isacharparenleft}{\kern0pt}\isavar{sS}\ \isavar{x}{\isacharparenright}{\kern0pt}{\isacharsemicolon}{\kern0pt}\ \isavar{ent}\ \isavar{{\isasymDelta}}\ {\isacharparenleft}{\kern0pt}\isavar{sS}\ \isavar{u}{\isacharparenright}{\kern0pt}{\isacharsemicolon}{\kern0pt}\ \isavar{ent}\ \isavar{{\isasymDelta}}\ {\isacharparenleft}{\kern0pt}\isavar{sS}\ \isavar{v}{\isacharparenright}{\kern0pt}{\isasymrbrakk}\ {\isasymLongrightarrow}\ \isavar{ent}\ \isavar{{\isasymDelta}}\ {\isacharparenleft}{\kern0pt}\isavar{sEq}\ \isavar{u}\ \isavar{x}{\isacharparenright}{\kern0pt}\isasep\isanewline%
}%
\SNIP{Hybrids-Paper-Statements:thm:gml-sng+1-2}{%
{\isasymlbrakk}\isaconst{gml{\isacharunderscore}{\kern0pt}pib}\ \isavar{sS}\ \isavar{sEq}\ \isavar{sMem}\ \isavar{sAll}\ \isavar{W}\ \isavar{HS}\ \isavar{ent}\ \isavar{sEmp}\ \isavar{sPair}\ \isavar{sUni}\ \isavar{sPow}\ \isavar{sSep}\ \isavar{sRep}{\isacharsemicolon}{\kern0pt}\ \isaconst{wfcW}\ \isavar{W}\ \isavar{{\isasymDelta}}{\isacharsemicolon}{\kern0pt}\ \isavar{ent}\ \isavar{{\isasymDelta}}\ {\isacharparenleft}{\kern0pt}\isavar{sEq}\ {\isacharparenleft}{\kern0pt}\isavar{sPair}\ \isavar{x}\ \isavar{x}{\isacharparenright}{\kern0pt}\ {\isacharparenleft}{\kern0pt}\isavar{sPair}\ \isavar{u}\ \isavar{v}{\isacharparenright}{\kern0pt}{\isacharparenright}{\kern0pt}{\isacharsemicolon}{\kern0pt}\ \isavar{ent}\ \isavar{{\isasymDelta}}\ {\isacharparenleft}{\kern0pt}\isavar{sS}\ \isavar{x}{\isacharparenright}{\kern0pt}{\isacharsemicolon}{\kern0pt}\ \isavar{ent}\ \isavar{{\isasymDelta}}\ {\isacharparenleft}{\kern0pt}\isavar{sS}\ \isavar{u}{\isacharparenright}{\kern0pt}{\isacharsemicolon}{\kern0pt}\ \isavar{ent}\ \isavar{{\isasymDelta}}\ {\isacharparenleft}{\kern0pt}\isavar{sS}\ \isavar{v}{\isacharparenright}{\kern0pt}{\isasymrbrakk}\ {\isasymLongrightarrow}\ \isavar{ent}\ \isavar{{\isasymDelta}}\ {\isacharparenleft}{\kern0pt}\isavar{sEq}\ \isavar{v}\ \isavar{x}{\isacharparenright}{\kern0pt}}%
}%
\SNIP{Hybrids-Paper-Statements:thm:gml-split-beta+1-0}{%
\isakeywordONE{thm}\isamarkupfalse%
\ gml{\isacharunderscore}{\kern0pt}split{\isacharunderscore}{\kern0pt}beta%
\isanewline%
}%
\SNIP{Hybrids-Paper-Statements:thm:gml-split-beta+1-1}{%
\isa{{\isasymlbrakk}\isaconst{gml{\isacharunderscore}{\kern0pt}pib}\ \isavar{sS}\ \isavar{sEq}\ \isavar{sMem}\ \isavar{sAll}\ \isavar{W}\ \isavar{HS}\ \isavar{ent}\ \isavar{sEmp}\ \isavar{sPair}\ \isavar{sUni}\ \isavar{sPow}\ \isavar{sSep}\ \isavar{sRep}{\isacharsemicolon}{\kern0pt}\ \isaconst{wfcW}\ \isavar{W}\ \isavar{{\isasymDelta}}{\isacharsemicolon}{\kern0pt}\ \isavar{ent}\ \isavar{{\isasymDelta}}\ {\isacharparenleft}{\kern0pt}\isavar{sS}\ \isavar{a}{\isacharparenright}{\kern0pt}{\isacharsemicolon}{\kern0pt}\ \isavar{W}\ \isavar{b}{\isacharsemicolon}{\kern0pt}\ {\isasymAnd}\isabound{{\isasymDelta}{\isacharprime}{\kern0pt}}\ \isabound{x}{\isachardot}{\kern0pt}\ {\isasymlbrakk}\isaconst{wfcW}\ \isavar{W}\ \isabound{{\isasymDelta}{\isacharprime}{\kern0pt}}{\isacharsemicolon}{\kern0pt}\ {\isasymAnd}\isabound{{\isasymphi}}{\isachardot}{\kern0pt}\ \isavar{ent}\ \isavar{{\isasymDelta}}\ \isabound{{\isasymphi}}\ {\isasymLongrightarrow}\ \isavar{ent}\ \isabound{{\isasymDelta}{\isacharprime}{\kern0pt}}\ \isabound{{\isasymphi}}{\isacharsemicolon}{\kern0pt}\ \isavar{ent}\ \isabound{{\isasymDelta}{\isacharprime}{\kern0pt}}\ {\isacharparenleft}{\kern0pt}\isavar{sS}\ \isabound{x}{\isacharparenright}{\kern0pt}{\isacharsemicolon}{\kern0pt}\ \isavar{ent}\ \isabound{{\isasymDelta}{\isacharprime}{\kern0pt}}\ {\isacharparenleft}{\kern0pt}\isavar{sMem}\ \isabound{x}\ \isavar{a}{\isacharparenright}{\kern0pt}{\isasymrbrakk}\ {\isasymLongrightarrow}\ \isavar{ent}\ \isabound{{\isasymDelta}{\isacharprime}{\kern0pt}}\ {\isacharparenleft}{\kern0pt}\isavar{sS}\ {\isacharparenleft}{\kern0pt}\isaconst{bsub}\ \isabound{x}\ \isavar{b}{\isacharparenright}{\kern0pt}{\isacharparenright}{\kern0pt}{\isacharsemicolon}{\kern0pt}\ \isavar{W}\ \isavar{C}{\isacharsemicolon}{\kern0pt}\ {\isasymAnd}\isabound{{\isasymDelta}{\isacharprime}{\kern0pt}}\ \isabound{z}{\isachardot}{\kern0pt}\ {\isasymlbrakk}\isaconst{wfcW}\ \isavar{W}\ \isabound{{\isasymDelta}{\isacharprime}{\kern0pt}}{\isacharsemicolon}{\kern0pt}\ {\isasymAnd}\isabound{{\isasymphi}}{\isachardot}{\kern0pt}\ \isavar{ent}\ \isavar{{\isasymDelta}}\ \isabound{{\isasymphi}}\ {\isasymLongrightarrow}\ \isavar{ent}\ \isabound{{\isasymDelta}{\isacharprime}{\kern0pt}}\ \isabound{{\isasymphi}}{\isacharsemicolon}{\kern0pt}\ \isavar{ent}\ \isabound{{\isasymDelta}{\isacharprime}{\kern0pt}}\ {\isacharparenleft}{\kern0pt}\isavar{sS}\ \isabound{z}{\isacharparenright}{\kern0pt}{\isacharsemicolon}{\kern0pt}\ \isavar{ent}\ \isabound{{\isasymDelta}{\isacharprime}{\kern0pt}}\ {\isacharparenleft}{\kern0pt}\isavar{sMem}\ \isabound{z}\ {\isacharparenleft}{\kern0pt}\isaconst{gml{\isacharunderscore}{\kern0pt}pib{\isachardot}{\kern0pt}gml{\isacharunderscore}{\kern0pt}sig}\ \isavar{sPair}\ \isavar{sUni}\ \isavar{sRep}\ \isavar{a}\ \isavar{b}{\isacharparenright}{\kern0pt}{\isacharparenright}{\kern0pt}{\isasymrbrakk}\ {\isasymLongrightarrow}\ \isavar{ent}\ \isabound{{\isasymDelta}{\isacharprime}{\kern0pt}}\ {\isacharparenleft}{\kern0pt}\isavar{sS}\ {\isacharparenleft}{\kern0pt}\isaconst{bsub}\ \isabound{z}\ \isavar{C}{\isacharparenright}{\kern0pt}{\isacharparenright}{\kern0pt}{\isacharsemicolon}{\kern0pt}\ \isavar{W}\ \isavar{d}{\isacharsemicolon}{\kern0pt}\ {\isasymAnd}\isabound{{\isasymDelta}{\isacharprime}{\kern0pt}}\ \isabound{x}\ \isabound{y}{\isachardot}{\kern0pt}\ {\isasymlbrakk}\isaconst{wfcW}\ \isavar{W}\ \isabound{{\isasymDelta}{\isacharprime}{\kern0pt}}{\isacharsemicolon}{\kern0pt}\ {\isasymAnd}\isabound{{\isasymphi}}{\isachardot}{\kern0pt}\ \isavar{ent}\ \isavar{{\isasymDelta}}\ \isabound{{\isasymphi}}\ {\isasymLongrightarrow}\ \isavar{ent}\ \isabound{{\isasymDelta}{\isacharprime}{\kern0pt}}\ \isabound{{\isasymphi}}{\isacharsemicolon}{\kern0pt}\ \isavar{ent}\ \isabound{{\isasymDelta}{\isacharprime}{\kern0pt}}\ {\isacharparenleft}{\kern0pt}\isavar{sS}\ \isabound{x}{\isacharparenright}{\kern0pt}{\isacharsemicolon}{\kern0pt}\ \isavar{ent}\ \isabound{{\isasymDelta}{\isacharprime}{\kern0pt}}\ {\isacharparenleft}{\kern0pt}\isavar{sMem}\ \isabound{x}\ \isavar{a}{\isacharparenright}{\kern0pt}{\isacharsemicolon}{\kern0pt}\ \isavar{ent}\ \isabound{{\isasymDelta}{\isacharprime}{\kern0pt}}\ {\isacharparenleft}{\kern0pt}\isavar{sS}\ \isabound{y}{\isacharparenright}{\kern0pt}{\isacharsemicolon}{\kern0pt}\ \isavar{ent}\ \isabound{{\isasymDelta}{\isacharprime}{\kern0pt}}\ {\isacharparenleft}{\kern0pt}\isavar{sMem}\ \isabound{y}\ {\isacharparenleft}{\kern0pt}\isaconst{bsub}\ \isabound{x}\ \isavar{b}{\isacharparenright}{\kern0pt}{\isacharparenright}{\kern0pt}{\isasymrbrakk}\ {\isasymLongrightarrow}\ \isavar{ent}\ \isabound{{\isasymDelta}{\isacharprime}{\kern0pt}}\ {\isacharparenleft}{\kern0pt}\isavar{sMem}\ {\isacharparenleft}{\kern0pt}\isaconst{gml{\isacharunderscore}{\kern0pt}s{\isadigit{2}}}\ \isavar{d}\ \isabound{x}\ \isabound{y}{\isacharparenright}{\kern0pt}\ {\isacharparenleft}{\kern0pt}\isaconst{bsub}\ {\isacharparenleft}{\kern0pt}\isaconst{gml{\isacharunderscore}{\kern0pt}pib{\isachardot}{\kern0pt}gml{\isacharunderscore}{\kern0pt}kp}\ \isavar{sPair}\ \isabound{x}\ \isabound{y}{\isacharparenright}{\kern0pt}\ \isavar{C}{\isacharparenright}{\kern0pt}{\isacharparenright}{\kern0pt}{\isacharsemicolon}{\kern0pt}\ \isavar{ent}\ \isavar{{\isasymDelta}}\ {\isacharparenleft}{\kern0pt}\isavar{sS}\ \isavar{x}{\isacharparenright}{\kern0pt}{\isacharsemicolon}{\kern0pt}\ \isavar{ent}\ \isavar{{\isasymDelta}}\ {\isacharparenleft}{\kern0pt}\isavar{sMem}\ \isavar{x}\ \isavar{a}{\isacharparenright}{\kern0pt}{\isacharsemicolon}{\kern0pt}\ \isavar{ent}\ \isavar{{\isasymDelta}}\ {\isacharparenleft}{\kern0pt}\isavar{sS}\ \isavar{y}{\isacharparenright}{\kern0pt}{\isacharsemicolon}{\kern0pt}\ \isavar{ent}\ \isavar{{\isasymDelta}}\ {\isacharparenleft}{\kern0pt}\isavar{sMem}\ \isavar{y}\ {\isacharparenleft}{\kern0pt}\isaconst{bsub}\ \isavar{x}\ \isavar{b}{\isacharparenright}{\kern0pt}{\isacharparenright}{\kern0pt}{\isasymrbrakk}\ {\isasymLongrightarrow}\ \isavar{ent}\ \isavar{{\isasymDelta}}\ {\isacharparenleft}{\kern0pt}\isavar{sEq}\ {\isacharparenleft}{\kern0pt}\isaconst{gml{\isacharunderscore}{\kern0pt}pib{\isachardot}{\kern0pt}gml{\isacharunderscore}{\kern0pt}split}\ \isavar{sEq}\ \isavar{sMem}\ \isavar{sPair}\ \isavar{sUni}\ \isavar{sSep}\ \isavar{d}\ {\isacharparenleft}{\kern0pt}\isaconst{gml{\isacharunderscore}{\kern0pt}pib{\isachardot}{\kern0pt}gml{\isacharunderscore}{\kern0pt}kp}\ \isavar{sPair}\ \isavar{x}\ \isavar{y}{\isacharparenright}{\kern0pt}{\isacharparenright}{\kern0pt}\ {\isacharparenleft}{\kern0pt}\isaconst{gml{\isacharunderscore}{\kern0pt}s{\isadigit{2}}}\ \isavar{d}\ \isavar{x}\ \isavar{y}{\isacharparenright}{\kern0pt}{\isacharparenright}{\kern0pt}}%
}%
\SNIP{Hybrids-Paper-Statements:thm:gml-split-mem+1-0}{%
\isakeywordONE{thm}\isamarkupfalse%
\ gml{\isacharunderscore}{\kern0pt}split{\isacharunderscore}{\kern0pt}mem%
\isanewline%
}%
\SNIP{Hybrids-Paper-Statements:thm:gml-split-mem+1-1}{%
\isa{{\isasymlbrakk}\isaconst{gml{\isacharunderscore}{\kern0pt}pib}\ \isavar{sS}\ \isavar{sEq}\ \isavar{sMem}\ \isavar{sAll}\ \isavar{W}\ \isavar{HS}\ \isavar{ent}\ \isavar{sEmp}\ \isavar{sPair}\ \isavar{sUni}\ \isavar{sPow}\ \isavar{sSep}\ \isavar{sRep}{\isacharsemicolon}{\kern0pt}\ \isaconst{wfcW}\ \isavar{W}\ \isavar{{\isasymDelta}}{\isacharsemicolon}{\kern0pt}\ \isavar{ent}\ \isavar{{\isasymDelta}}\ {\isacharparenleft}{\kern0pt}\isavar{sS}\ \isavar{a}{\isacharparenright}{\kern0pt}{\isacharsemicolon}{\kern0pt}\ \isavar{W}\ \isavar{b}{\isacharsemicolon}{\kern0pt}\ {\isasymAnd}\isabound{{\isasymDelta}{\isacharprime}{\kern0pt}}\ \isabound{x}{\isachardot}{\kern0pt}\ {\isasymlbrakk}\isaconst{wfcW}\ \isavar{W}\ \isabound{{\isasymDelta}{\isacharprime}{\kern0pt}}{\isacharsemicolon}{\kern0pt}\ {\isasymAnd}\isabound{{\isasymphi}}{\isachardot}{\kern0pt}\ \isavar{ent}\ \isavar{{\isasymDelta}}\ \isabound{{\isasymphi}}\ {\isasymLongrightarrow}\ \isavar{ent}\ \isabound{{\isasymDelta}{\isacharprime}{\kern0pt}}\ \isabound{{\isasymphi}}{\isacharsemicolon}{\kern0pt}\ \isavar{ent}\ \isabound{{\isasymDelta}{\isacharprime}{\kern0pt}}\ {\isacharparenleft}{\kern0pt}\isavar{sS}\ \isabound{x}{\isacharparenright}{\kern0pt}{\isacharsemicolon}{\kern0pt}\ \isavar{ent}\ \isabound{{\isasymDelta}{\isacharprime}{\kern0pt}}\ {\isacharparenleft}{\kern0pt}\isavar{sMem}\ \isabound{x}\ \isavar{a}{\isacharparenright}{\kern0pt}{\isasymrbrakk}\ {\isasymLongrightarrow}\ \isavar{ent}\ \isabound{{\isasymDelta}{\isacharprime}{\kern0pt}}\ {\isacharparenleft}{\kern0pt}\isavar{sS}\ {\isacharparenleft}{\kern0pt}\isaconst{bsub}\ \isabound{x}\ \isavar{b}{\isacharparenright}{\kern0pt}{\isacharparenright}{\kern0pt}{\isacharsemicolon}{\kern0pt}\ \isavar{W}\ \isavar{C}{\isacharsemicolon}{\kern0pt}\ {\isasymAnd}\isabound{{\isasymDelta}{\isacharprime}{\kern0pt}}\ \isabound{z}{\isachardot}{\kern0pt}\ {\isasymlbrakk}\isaconst{wfcW}\ \isavar{W}\ \isabound{{\isasymDelta}{\isacharprime}{\kern0pt}}{\isacharsemicolon}{\kern0pt}\ {\isasymAnd}\isabound{{\isasymphi}}{\isachardot}{\kern0pt}\ \isavar{ent}\ \isavar{{\isasymDelta}}\ \isabound{{\isasymphi}}\ {\isasymLongrightarrow}\ \isavar{ent}\ \isabound{{\isasymDelta}{\isacharprime}{\kern0pt}}\ \isabound{{\isasymphi}}{\isacharsemicolon}{\kern0pt}\ \isavar{ent}\ \isabound{{\isasymDelta}{\isacharprime}{\kern0pt}}\ {\isacharparenleft}{\kern0pt}\isavar{sS}\ \isabound{z}{\isacharparenright}{\kern0pt}{\isacharsemicolon}{\kern0pt}\ \isavar{ent}\ \isabound{{\isasymDelta}{\isacharprime}{\kern0pt}}\ {\isacharparenleft}{\kern0pt}\isavar{sMem}\ \isabound{z}\ {\isacharparenleft}{\kern0pt}\isaconst{gml{\isacharunderscore}{\kern0pt}pib{\isachardot}{\kern0pt}gml{\isacharunderscore}{\kern0pt}sig}\ \isavar{sPair}\ \isavar{sUni}\ \isavar{sRep}\ \isavar{a}\ \isavar{b}{\isacharparenright}{\kern0pt}{\isacharparenright}{\kern0pt}{\isasymrbrakk}\ {\isasymLongrightarrow}\ \isavar{ent}\ \isabound{{\isasymDelta}{\isacharprime}{\kern0pt}}\ {\isacharparenleft}{\kern0pt}\isavar{sS}\ {\isacharparenleft}{\kern0pt}\isaconst{bsub}\ \isabound{z}\ \isavar{C}{\isacharparenright}{\kern0pt}{\isacharparenright}{\kern0pt}{\isacharsemicolon}{\kern0pt}\ \isavar{W}\ \isavar{d}{\isacharsemicolon}{\kern0pt}\ {\isasymAnd}\isabound{{\isasymDelta}{\isacharprime}{\kern0pt}}\ \isabound{x}\ \isabound{y}{\isachardot}{\kern0pt}\ {\isasymlbrakk}\isaconst{wfcW}\ \isavar{W}\ \isabound{{\isasymDelta}{\isacharprime}{\kern0pt}}{\isacharsemicolon}{\kern0pt}\ {\isasymAnd}\isabound{{\isasymphi}}{\isachardot}{\kern0pt}\ \isavar{ent}\ \isavar{{\isasymDelta}}\ \isabound{{\isasymphi}}\ {\isasymLongrightarrow}\ \isavar{ent}\ \isabound{{\isasymDelta}{\isacharprime}{\kern0pt}}\ \isabound{{\isasymphi}}{\isacharsemicolon}{\kern0pt}\ \isavar{ent}\ \isabound{{\isasymDelta}{\isacharprime}{\kern0pt}}\ {\isacharparenleft}{\kern0pt}\isavar{sS}\ \isabound{x}{\isacharparenright}{\kern0pt}{\isacharsemicolon}{\kern0pt}\ \isavar{ent}\ \isabound{{\isasymDelta}{\isacharprime}{\kern0pt}}\ {\isacharparenleft}{\kern0pt}\isavar{sMem}\ \isabound{x}\ \isavar{a}{\isacharparenright}{\kern0pt}{\isacharsemicolon}{\kern0pt}\ \isavar{ent}\ \isabound{{\isasymDelta}{\isacharprime}{\kern0pt}}\ {\isacharparenleft}{\kern0pt}\isavar{sS}\ \isabound{y}{\isacharparenright}{\kern0pt}{\isacharsemicolon}{\kern0pt}\ \isavar{ent}\ \isabound{{\isasymDelta}{\isacharprime}{\kern0pt}}\ {\isacharparenleft}{\kern0pt}\isavar{sMem}\ \isabound{y}\ {\isacharparenleft}{\kern0pt}\isaconst{bsub}\ \isabound{x}\ \isavar{b}{\isacharparenright}{\kern0pt}{\isacharparenright}{\kern0pt}{\isasymrbrakk}\ {\isasymLongrightarrow}\ \isavar{ent}\ \isabound{{\isasymDelta}{\isacharprime}{\kern0pt}}\ {\isacharparenleft}{\kern0pt}\isavar{sMem}\ {\isacharparenleft}{\kern0pt}\isaconst{gml{\isacharunderscore}{\kern0pt}s{\isadigit{2}}}\ \isavar{d}\ \isabound{x}\ \isabound{y}{\isacharparenright}{\kern0pt}\ {\isacharparenleft}{\kern0pt}\isaconst{bsub}\ {\isacharparenleft}{\kern0pt}\isaconst{gml{\isacharunderscore}{\kern0pt}pib{\isachardot}{\kern0pt}gml{\isacharunderscore}{\kern0pt}kp}\ \isavar{sPair}\ \isabound{x}\ \isabound{y}{\isacharparenright}{\kern0pt}\ \isavar{C}{\isacharparenright}{\kern0pt}{\isacharparenright}{\kern0pt}{\isacharsemicolon}{\kern0pt}\ \isavar{ent}\ \isavar{{\isasymDelta}}\ {\isacharparenleft}{\kern0pt}\isavar{sMem}\ \isavar{c}\ {\isacharparenleft}{\kern0pt}\isaconst{gml{\isacharunderscore}{\kern0pt}pib{\isachardot}{\kern0pt}gml{\isacharunderscore}{\kern0pt}sig}\ \isavar{sPair}\ \isavar{sUni}\ \isavar{sRep}\ \isavar{a}\ \isavar{b}{\isacharparenright}{\kern0pt}{\isacharparenright}{\kern0pt}{\isasymrbrakk}\ {\isasymLongrightarrow}\ \isavar{ent}\ \isavar{{\isasymDelta}}\ {\isacharparenleft}{\kern0pt}\isavar{sMem}\ {\isacharparenleft}{\kern0pt}\isaconst{gml{\isacharunderscore}{\kern0pt}pib{\isachardot}{\kern0pt}gml{\isacharunderscore}{\kern0pt}split}\ \isavar{sEq}\ \isavar{sMem}\ \isavar{sPair}\ \isavar{sUni}\ \isavar{sSep}\ \isavar{d}\ \isavar{c}{\isacharparenright}{\kern0pt}\ {\isacharparenleft}{\kern0pt}\isaconst{bsub}\ \isavar{c}\ \isavar{C}{\isacharparenright}{\kern0pt}{\isacharparenright}{\kern0pt}}%
}%
\SNIP{Hybrids-Paper-Statements:thm:gml-suc-memI2+1-0}{%
\isakeywordONE{thm}\isamarkupfalse%
\ gml{\isacharunderscore}{\kern0pt}suc{\isacharunderscore}{\kern0pt}memI{\isadigit{2}}%
\isanewline%
}%
\SNIP{Hybrids-Paper-Statements:thm:gml-suc-memI2+1-1}{%
\isa{{\isasymlbrakk}\isaconst{gml{\isacharunderscore}{\kern0pt}pib}\ \isavar{sS}\ \isavar{sEq}\ \isavar{sMem}\ \isavar{sAll}\ \isavar{W}\ \isavar{HS}\ \isavar{ent}\ \isavar{sEmp}\ \isavar{sPair}\ \isavar{sUni}\ \isavar{sPow}\ \isavar{sSep}\ \isavar{sRep}{\isacharsemicolon}{\kern0pt}\ \isavar{ent}\ \isavar{{\isasymDelta}}\ {\isacharparenleft}{\kern0pt}\isavar{sS}\ \isavar{x}{\isacharparenright}{\kern0pt}{\isasymrbrakk}\ {\isasymLongrightarrow}\ \isavar{ent}\ \isavar{{\isasymDelta}}\ {\isacharparenleft}{\kern0pt}\isavar{sMem}\ \isavar{x}\ {\isacharparenleft}{\kern0pt}\isaconst{gml{\isacharunderscore}{\kern0pt}pib{\isachardot}{\kern0pt}gml{\isacharunderscore}{\kern0pt}suc}\ \isavar{sPair}\ \isavar{sUni}\ \isavar{x}{\isacharparenright}{\kern0pt}{\isacharparenright}{\kern0pt}}%
}%
\SNIP{Hybrids-Paper-Statements:thm:gml-suc-ne0+1-0}{%
\isakeywordONE{thm}\isamarkupfalse%
\ gml{\isacharunderscore}{\kern0pt}suc{\isacharunderscore}{\kern0pt}ne{\isadigit{0}}%
\isanewline%
}%
\SNIP{Hybrids-Paper-Statements:thm:gml-suc-ne0+1-1}{%
\isa{{\isasymlbrakk}\isaconst{gml{\isacharunderscore}{\kern0pt}pib}\ \isavar{sS}\ \isavar{sEq}\ \isavar{sMem}\ \isavar{sAll}\ \isavar{W}\ \isavar{HS}\ \isavar{ent}\ \isavar{sEmp}\ \isavar{sPair}\ \isavar{sUni}\ \isavar{sPow}\ \isavar{sSep}\ \isavar{sRep}{\isacharsemicolon}{\kern0pt}\ \isavar{ent}\ \isavar{{\isasymDelta}}\ {\isacharparenleft}{\kern0pt}\isavar{sEq}\ {\isacharparenleft}{\kern0pt}\isaconst{gml{\isacharunderscore}{\kern0pt}pib{\isachardot}{\kern0pt}gml{\isacharunderscore}{\kern0pt}suc}\ \isavar{sPair}\ \isavar{sUni}\ \isavar{m}{\isacharparenright}{\kern0pt}\ \isavar{sEmp}{\isacharparenright}{\kern0pt}{\isacharsemicolon}{\kern0pt}\ \isavar{ent}\ \isavar{{\isasymDelta}}\ {\isacharparenleft}{\kern0pt}\isavar{sS}\ \isavar{m}{\isacharparenright}{\kern0pt}{\isacharsemicolon}{\kern0pt}\ \isavar{W}\ \isavar{G}{\isasymrbrakk}\ {\isasymLongrightarrow}\ \isavar{ent}\ \isavar{{\isasymDelta}}\ \isavar{G}}%
}%
\SNIP{Hybrids-Paper-Statements:thm:gml-uPr-D+1-0}{%
\isakeywordONE{thm}\isamarkupfalse%
\ gml{\isacharunderscore}{\kern0pt}uPr{\isacharunderscore}{\kern0pt}D%
\isanewline%
}%
\SNIP{Hybrids-Paper-Statements:thm:gml-uPr-D+1-1}{%
\isa{{\isasymlbrakk}\isaconst{gml{\isacharunderscore}{\kern0pt}pib}\ \isavar{sS}\ \isavar{sEq}\ \isavar{sMem}\ \isavar{sAll}\ \isavar{W}\ \isavar{HS}\ \isavar{ent}\ \isavar{sEmp}\ \isavar{sPair}\ \isavar{sUni}\ \isavar{sPow}\ \isavar{sSep}\ \isavar{sRep}{\isacharsemicolon}{\kern0pt}\ \isaconst{wfcW}\ \isavar{W}\ \isavar{{\isasymDelta}}{\isacharsemicolon}{\kern0pt}\ \isavar{ent}\ \isavar{{\isasymDelta}}\ {\isacharparenleft}{\kern0pt}\isavar{sS}\ \isavar{p}{\isacharparenright}{\kern0pt}{\isacharsemicolon}{\kern0pt}\ \isavar{ent}\ \isavar{{\isasymDelta}}\ {\isacharparenleft}{\kern0pt}\isavar{sS}\ \isavar{i}{\isacharparenright}{\kern0pt}{\isacharsemicolon}{\kern0pt}\ \isavar{ent}\ \isavar{{\isasymDelta}}\ {\isacharparenleft}{\kern0pt}\isavar{sS}\ \isavar{v}{\isacharparenright}{\kern0pt}{\isacharsemicolon}{\kern0pt}\ \isavar{ent}\ \isavar{{\isasymDelta}}\ {\isacharparenleft}{\kern0pt}\isaconst{gset{\isacharunderscore}{\kern0pt}ops{\isachardot}{\kern0pt}gml{\isacharunderscore}{\kern0pt}uPr}\ \isavar{sEq}\ \isavar{sMem}\ \isavar{sAll}\ \isavar{p}\ \isavar{i}\ \isavar{v}{\isacharparenright}{\kern0pt}{\isasymrbrakk}\ {\isasymLongrightarrow}\ \isavar{ent}\ \isavar{{\isasymDelta}}\ {\isacharparenleft}{\kern0pt}\isavar{sEq}\ \isavar{p}\ {\isacharparenleft}{\kern0pt}\isaconst{gml{\isacharunderscore}{\kern0pt}pib{\isachardot}{\kern0pt}gml{\isacharunderscore}{\kern0pt}kp}\ \isavar{sPair}\ \isavar{i}\ \isavar{v}{\isacharparenright}{\kern0pt}{\isacharparenright}{\kern0pt}}%
}%
\SNIP{Hybrids-Paper-Statements:thm:gml-uniE+1-0}{%
\isakeywordONE{thm}\isamarkupfalse%
\ gml{\isacharunderscore}{\kern0pt}uniE%
\isanewline%
}%
\SNIP{Hybrids-Paper-Statements:thm:gml-uniE+1-1}{%
\isa{{\isasymlbrakk}\isaconst{gml{\isacharunderscore}{\kern0pt}pib}\ \isavar{sS}\ \isavar{sEq}\ \isavar{sMem}\ \isavar{sAll}\ \isavar{W}\ \isavar{HS}\ \isavar{ent}\ \isavar{sEmp}\ \isavar{sPair}\ \isavar{sUni}\ \isavar{sPow}\ \isavar{sSep}\ \isavar{sRep}{\isacharsemicolon}{\kern0pt}\ \isaconst{wfcW}\ \isavar{W}\ \isavar{{\isasymDelta}}{\isacharsemicolon}{\kern0pt}\ \isavar{ent}\ \isavar{{\isasymDelta}}\ {\isacharparenleft}{\kern0pt}\isavar{sMem}\ \isavar{x}\ {\isacharparenleft}{\kern0pt}\isavar{sUni}\ \isavar{a}{\isacharparenright}{\kern0pt}{\isacharparenright}{\kern0pt}{\isacharsemicolon}{\kern0pt}\ \isavar{ent}\ \isavar{{\isasymDelta}}\ {\isacharparenleft}{\kern0pt}\isavar{sS}\ \isavar{a}{\isacharparenright}{\kern0pt}{\isacharsemicolon}{\kern0pt}\ {\isasymAnd}\isabound{{\isasymDelta}{\isacharprime}{\kern0pt}}\ \isabound{y}{\isachardot}{\kern0pt}\ {\isasymlbrakk}\isaconst{wfcW}\ \isavar{W}\ \isabound{{\isasymDelta}{\isacharprime}{\kern0pt}}{\isacharsemicolon}{\kern0pt}\ {\isasymAnd}\isabound{{\isasymphi}}{\isachardot}{\kern0pt}\ \isavar{ent}\ \isavar{{\isasymDelta}}\ \isabound{{\isasymphi}}\ {\isasymLongrightarrow}\ \isavar{ent}\ \isabound{{\isasymDelta}{\isacharprime}{\kern0pt}}\ \isabound{{\isasymphi}}{\isacharsemicolon}{\kern0pt}\ \isavar{ent}\ \isabound{{\isasymDelta}{\isacharprime}{\kern0pt}}\ {\isacharparenleft}{\kern0pt}\isavar{sS}\ \isabound{y}{\isacharparenright}{\kern0pt}{\isacharsemicolon}{\kern0pt}\ \isavar{ent}\ \isabound{{\isasymDelta}{\isacharprime}{\kern0pt}}\ {\isacharparenleft}{\kern0pt}\isavar{sMem}\ \isabound{y}\ \isavar{a}{\isacharparenright}{\kern0pt}{\isacharsemicolon}{\kern0pt}\ \isavar{ent}\ \isabound{{\isasymDelta}{\isacharprime}{\kern0pt}}\ {\isacharparenleft}{\kern0pt}\isavar{sMem}\ \isavar{x}\ \isabound{y}{\isacharparenright}{\kern0pt}{\isasymrbrakk}\ {\isasymLongrightarrow}\ \isavar{ent}\ \isabound{{\isasymDelta}{\isacharprime}{\kern0pt}}\ \isavar{G}{\isasymrbrakk}\ {\isasymLongrightarrow}\ \isavar{ent}\ \isavar{{\isasymDelta}}\ \isavar{G}}%
}%
\SNIP{Hybrids-Paper-Statements:thm:gml-unv-id+1-0}{%
\isakeywordONE{thm}\isamarkupfalse%
\ gml{\isacharunderscore}{\kern0pt}unv{\isacharunderscore}{\kern0pt}id%
\isanewline%
}%
\SNIP{Hybrids-Paper-Statements:thm:gml-unv-id+1-1}{%
\isa{{\isasymlbrakk}\isaconst{gml{\isacharunderscore}{\kern0pt}pib}\ \isavar{sS}\ \isavar{sEq}\ \isavar{sMem}\ \isavar{sAll}\ \isavar{W}\ \isavar{HS}\ \isavar{ent}\ \isavar{sEmp}\ \isavar{sPair}\ \isavar{sUni}\ \isavar{sPow}\ \isavar{sSep}\ \isavar{sRep}{\isacharsemicolon}{\kern0pt}\ \isaconst{wfcW}\ \isavar{W}\ \isavar{{\isasymDelta}}{\isacharsemicolon}{\kern0pt}\ \isavar{ent}\ \isavar{{\isasymDelta}}\ {\isacharparenleft}{\kern0pt}\isavar{sS}\ \isavar{u}{\isacharparenright}{\kern0pt}{\isacharsemicolon}{\kern0pt}\ \isavar{ent}\ \isavar{{\isasymDelta}}\ {\isacharparenleft}{\kern0pt}\isaconst{gset{\isacharunderscore}{\kern0pt}ops{\isachardot}{\kern0pt}gml{\isacharunderscore}{\kern0pt}UnivF}\ \isavar{sEq}\ \isavar{sMem}\ \isavar{sAll}\ \isavar{u}{\isacharparenright}{\kern0pt}{\isacharsemicolon}{\kern0pt}\ \isavar{ent}\ \isavar{{\isasymDelta}}\ {\isacharparenleft}{\kern0pt}\isavar{sMem}\ \isavar{a}\ \isavar{u}{\isacharparenright}{\kern0pt}{\isacharsemicolon}{\kern0pt}\ \isavar{ent}\ \isavar{{\isasymDelta}}\ {\isacharparenleft}{\kern0pt}\isavar{sMem}\ \isavar{x}\ \isavar{a}{\isacharparenright}{\kern0pt}{\isacharsemicolon}{\kern0pt}\ \isavar{ent}\ \isavar{{\isasymDelta}}\ {\isacharparenleft}{\kern0pt}\isavar{sMem}\ \isavar{y}\ \isavar{a}{\isacharparenright}{\kern0pt}{\isasymrbrakk}\ {\isasymLongrightarrow}\ \isavar{ent}\ \isavar{{\isasymDelta}}\ {\isacharparenleft}{\kern0pt}\isavar{sMem}\ {\isacharparenleft}{\kern0pt}\isaconst{gml{\isacharunderscore}{\kern0pt}pib{\isachardot}{\kern0pt}gml{\isacharunderscore}{\kern0pt}idS}\ \isavar{sEq}\ \isavar{sEmp}\ \isavar{sPair}\ \isavar{sSep}\ \isavar{x}\ \isavar{y}{\isacharparenright}{\kern0pt}\ \isavar{u}{\isacharparenright}{\kern0pt}}%
}%
\SNIP{Hybrids-Paper-Statements:thm:gml-unv-pi+1-0}{%
\isakeywordONE{thm}\isamarkupfalse%
\ gml{\isacharunderscore}{\kern0pt}unv{\isacharunderscore}{\kern0pt}pi%
\isanewline%
}%
\SNIP{Hybrids-Paper-Statements:thm:gml-unv-pi+1-1}{%
\isa{{\isasymlbrakk}\isaconst{gml{\isacharunderscore}{\kern0pt}pib}\ \isavar{sS}\ \isavar{sEq}\ \isavar{sMem}\ \isavar{sAll}\ \isavar{W}\ \isavar{HS}\ \isavar{ent}\ \isavar{sEmp}\ \isavar{sPair}\ \isavar{sUni}\ \isavar{sPow}\ \isavar{sSep}\ \isavar{sRep}{\isacharsemicolon}{\kern0pt}\ \isaconst{wfcW}\ \isavar{W}\ \isavar{{\isasymDelta}}{\isacharsemicolon}{\kern0pt}\ \isavar{ent}\ \isavar{{\isasymDelta}}\ {\isacharparenleft}{\kern0pt}\isavar{sS}\ \isavar{u}{\isacharparenright}{\kern0pt}{\isacharsemicolon}{\kern0pt}\ \isavar{ent}\ \isavar{{\isasymDelta}}\ {\isacharparenleft}{\kern0pt}\isaconst{gset{\isacharunderscore}{\kern0pt}ops{\isachardot}{\kern0pt}gml{\isacharunderscore}{\kern0pt}Univ}\ \isavar{sEq}\ \isavar{sMem}\ \isavar{sAll}\ \isavar{u}{\isacharparenright}{\kern0pt}{\isacharsemicolon}{\kern0pt}\ \isavar{ent}\ \isavar{{\isasymDelta}}\ {\isacharparenleft}{\kern0pt}\isavar{sS}\ \isavar{a}{\isacharparenright}{\kern0pt}{\isacharsemicolon}{\kern0pt}\ \isavar{ent}\ \isavar{{\isasymDelta}}\ {\isacharparenleft}{\kern0pt}\isavar{sMem}\ \isavar{a}\ \isavar{u}{\isacharparenright}{\kern0pt}{\isacharsemicolon}{\kern0pt}\ \isavar{W}\ \isavar{b}{\isacharsemicolon}{\kern0pt}\ {\isasymAnd}\isabound{{\isasymDelta}{\isacharprime}{\kern0pt}}\ \isabound{x}{\isachardot}{\kern0pt}\ {\isasymlbrakk}\isaconst{wfcW}\ \isavar{W}\ \isabound{{\isasymDelta}{\isacharprime}{\kern0pt}}{\isacharsemicolon}{\kern0pt}\ {\isasymAnd}\isabound{{\isasymphi}}{\isachardot}{\kern0pt}\ \isavar{ent}\ \isavar{{\isasymDelta}}\ \isabound{{\isasymphi}}\ {\isasymLongrightarrow}\ \isavar{ent}\ \isabound{{\isasymDelta}{\isacharprime}{\kern0pt}}\ \isabound{{\isasymphi}}{\isacharsemicolon}{\kern0pt}\ \isavar{ent}\ \isabound{{\isasymDelta}{\isacharprime}{\kern0pt}}\ {\isacharparenleft}{\kern0pt}\isavar{sS}\ \isabound{x}{\isacharparenright}{\kern0pt}{\isacharsemicolon}{\kern0pt}\ \isavar{ent}\ \isabound{{\isasymDelta}{\isacharprime}{\kern0pt}}\ {\isacharparenleft}{\kern0pt}\isavar{sMem}\ \isabound{x}\ \isavar{a}{\isacharparenright}{\kern0pt}{\isasymrbrakk}\ {\isasymLongrightarrow}\ \isavar{ent}\ \isabound{{\isasymDelta}{\isacharprime}{\kern0pt}}\ {\isacharparenleft}{\kern0pt}\isavar{sMem}\ {\isacharparenleft}{\kern0pt}\isaconst{bsub}\ \isabound{x}\ \isavar{b}{\isacharparenright}{\kern0pt}\ \isavar{u}{\isacharparenright}{\kern0pt}{\isasymrbrakk}\ {\isasymLongrightarrow}\ \isavar{ent}\ \isavar{{\isasymDelta}}\ {\isacharparenleft}{\kern0pt}\isavar{sMem}\ {\isacharparenleft}{\kern0pt}\isaconst{gml{\isacharunderscore}{\kern0pt}pib{\isachardot}{\kern0pt}gml{\isacharunderscore}{\kern0pt}pi}\ \isavar{sEq}\ \isavar{sMem}\ \isavar{sAll}\ \isavar{sPair}\ \isavar{sUni}\ \isavar{sPow}\ \isavar{sSep}\ \isavar{sRep}\ \isavar{a}\ \isavar{b}{\isacharparenright}{\kern0pt}\ \isavar{u}{\isacharparenright}{\kern0pt}}%
}%
\SNIP{Hybrids-Paper-Statements:thm:gml-unv-plus+1-0}{%
\isakeywordONE{thm}\isamarkupfalse%
\ gml{\isacharunderscore}{\kern0pt}unv{\isacharunderscore}{\kern0pt}plus%
\isanewline%
}%
\SNIP{Hybrids-Paper-Statements:thm:gml-unv-plus+1-1}{%
\isa{{\isasymlbrakk}\isaconst{gml{\isacharunderscore}{\kern0pt}pib}\ \isavar{sS}\ \isavar{sEq}\ \isavar{sMem}\ \isavar{sAll}\ \isavar{W}\ \isavar{HS}\ \isavar{ent}\ \isavar{sEmp}\ \isavar{sPair}\ \isavar{sUni}\ \isavar{sPow}\ \isavar{sSep}\ \isavar{sRep}{\isacharsemicolon}{\kern0pt}\ \isaconst{wfcW}\ \isavar{W}\ \isavar{{\isasymDelta}}{\isacharsemicolon}{\kern0pt}\ \isavar{ent}\ \isavar{{\isasymDelta}}\ {\isacharparenleft}{\kern0pt}\isavar{sS}\ \isavar{u}{\isacharparenright}{\kern0pt}{\isacharsemicolon}{\kern0pt}\ \isavar{ent}\ \isavar{{\isasymDelta}}\ {\isacharparenleft}{\kern0pt}\isaconst{gset{\isacharunderscore}{\kern0pt}ops{\isachardot}{\kern0pt}gml{\isacharunderscore}{\kern0pt}UnivF}\ \isavar{sEq}\ \isavar{sMem}\ \isavar{sAll}\ \isavar{u}{\isacharparenright}{\kern0pt}{\isacharsemicolon}{\kern0pt}\ \isavar{ent}\ \isavar{{\isasymDelta}}\ {\isacharparenleft}{\kern0pt}\isavar{sMem}\ \isavar{a}\ \isavar{u}{\isacharparenright}{\kern0pt}{\isacharsemicolon}{\kern0pt}\ \isavar{ent}\ \isavar{{\isasymDelta}}\ {\isacharparenleft}{\kern0pt}\isavar{sMem}\ \isavar{b}\ \isavar{u}{\isacharparenright}{\kern0pt}{\isasymrbrakk}\ {\isasymLongrightarrow}\ \isavar{ent}\ \isavar{{\isasymDelta}}\ {\isacharparenleft}{\kern0pt}\isavar{sMem}\ {\isacharparenleft}{\kern0pt}\isaconst{gml{\isacharunderscore}{\kern0pt}pib{\isachardot}{\kern0pt}gml{\isacharunderscore}{\kern0pt}plus}\ \isavar{sEmp}\ \isavar{sPair}\ \isavar{sUni}\ \isavar{sRep}\ \isavar{a}\ \isavar{b}{\isacharparenright}{\kern0pt}\ \isavar{u}{\isacharparenright}{\kern0pt}}%
}%
\SNIP{Hybrids-Paper-Statements:thm:gml-unv-sig+1-0}{%
\isakeywordONE{thm}\isamarkupfalse%
\ gml{\isacharunderscore}{\kern0pt}unv{\isacharunderscore}{\kern0pt}sig%
\isanewline%
}%
\SNIP{Hybrids-Paper-Statements:thm:gml-unv-sig+1-1}{%
\isa{{\isasymlbrakk}\isaconst{gml{\isacharunderscore}{\kern0pt}pib}\ \isavar{sS}\ \isavar{sEq}\ \isavar{sMem}\ \isavar{sAll}\ \isavar{W}\ \isavar{HS}\ \isavar{ent}\ \isavar{sEmp}\ \isavar{sPair}\ \isavar{sUni}\ \isavar{sPow}\ \isavar{sSep}\ \isavar{sRep}{\isacharsemicolon}{\kern0pt}\ \isaconst{wfcW}\ \isavar{W}\ \isavar{{\isasymDelta}}{\isacharsemicolon}{\kern0pt}\ \isavar{ent}\ \isavar{{\isasymDelta}}\ {\isacharparenleft}{\kern0pt}\isavar{sS}\ \isavar{u}{\isacharparenright}{\kern0pt}{\isacharsemicolon}{\kern0pt}\ \isavar{ent}\ \isavar{{\isasymDelta}}\ {\isacharparenleft}{\kern0pt}\isaconst{gset{\isacharunderscore}{\kern0pt}ops{\isachardot}{\kern0pt}gml{\isacharunderscore}{\kern0pt}Univ}\ \isavar{sEq}\ \isavar{sMem}\ \isavar{sAll}\ \isavar{u}{\isacharparenright}{\kern0pt}{\isacharsemicolon}{\kern0pt}\ \isavar{ent}\ \isavar{{\isasymDelta}}\ {\isacharparenleft}{\kern0pt}\isavar{sMem}\ \isavar{a}\ \isavar{u}{\isacharparenright}{\kern0pt}{\isacharsemicolon}{\kern0pt}\ \isavar{W}\ \isavar{b}{\isacharsemicolon}{\kern0pt}\ {\isasymAnd}\isabound{{\isasymDelta}{\isacharprime}{\kern0pt}}\ \isabound{x}{\isachardot}{\kern0pt}\ {\isasymlbrakk}\isaconst{wfcW}\ \isavar{W}\ \isabound{{\isasymDelta}{\isacharprime}{\kern0pt}}{\isacharsemicolon}{\kern0pt}\ {\isasymAnd}\isabound{{\isasymphi}}{\isachardot}{\kern0pt}\ \isavar{ent}\ \isavar{{\isasymDelta}}\ \isabound{{\isasymphi}}\ {\isasymLongrightarrow}\ \isavar{ent}\ \isabound{{\isasymDelta}{\isacharprime}{\kern0pt}}\ \isabound{{\isasymphi}}{\isacharsemicolon}{\kern0pt}\ \isavar{ent}\ \isabound{{\isasymDelta}{\isacharprime}{\kern0pt}}\ {\isacharparenleft}{\kern0pt}\isavar{sS}\ \isabound{x}{\isacharparenright}{\kern0pt}{\isacharsemicolon}{\kern0pt}\ \isavar{ent}\ \isabound{{\isasymDelta}{\isacharprime}{\kern0pt}}\ {\isacharparenleft}{\kern0pt}\isavar{sMem}\ \isabound{x}\ \isavar{a}{\isacharparenright}{\kern0pt}{\isasymrbrakk}\ {\isasymLongrightarrow}\ \isavar{ent}\ \isabound{{\isasymDelta}{\isacharprime}{\kern0pt}}\ {\isacharparenleft}{\kern0pt}\isavar{sMem}\ {\isacharparenleft}{\kern0pt}\isaconst{bsub}\ \isabound{x}\ \isavar{b}{\isacharparenright}{\kern0pt}\ \isavar{u}{\isacharparenright}{\kern0pt}{\isasymrbrakk}\ {\isasymLongrightarrow}\ \isavar{ent}\ \isavar{{\isasymDelta}}\ {\isacharparenleft}{\kern0pt}\isavar{sMem}\ {\isacharparenleft}{\kern0pt}\isaconst{gml{\isacharunderscore}{\kern0pt}pib{\isachardot}{\kern0pt}gml{\isacharunderscore}{\kern0pt}sig}\ \isavar{sPair}\ \isavar{sUni}\ \isavar{sRep}\ \isavar{a}\ \isavar{b}{\isacharparenright}{\kern0pt}\ \isavar{u}{\isacharparenright}{\kern0pt}}%
}%
\SNIP{Hybrids-Paper-Statements:thm:gml-uu-memI+1-0}{%
\isakeywordONE{thm}\isamarkupfalse%
\ gml{\isacharunderscore}{\kern0pt}uu{\isacharunderscore}{\kern0pt}memI%
\isanewline%
}%
\SNIP{Hybrids-Paper-Statements:thm:gml-uu-memI+1-1}{%
\isa{{\isasymlbrakk}\isaconst{gml{\isacharunderscore}{\kern0pt}pib}\ \isavar{sS}\ \isavar{sEq}\ \isavar{sMem}\ \isavar{sAll}\ \isavar{W}\ \isavar{HS}\ \isavar{ent}\ \isavar{sEmp}\ \isavar{sPair}\ \isavar{sUni}\ \isavar{sPow}\ \isavar{sSep}\ \isavar{sRep}{\isacharsemicolon}{\kern0pt}\ \isavar{ent}\ \isavar{{\isasymDelta}}\ {\isacharparenleft}{\kern0pt}\isavar{sMem}\ {\isacharparenleft}{\kern0pt}\isaconst{gml{\isacharunderscore}{\kern0pt}pib{\isachardot}{\kern0pt}gml{\isacharunderscore}{\kern0pt}kp}\ \isavar{sPair}\ \isavar{x}\ \isavar{y}{\isacharparenright}{\kern0pt}\ \isavar{f}{\isacharparenright}{\kern0pt}{\isacharsemicolon}{\kern0pt}\ \isavar{ent}\ \isavar{{\isasymDelta}}\ {\isacharparenleft}{\kern0pt}\isavar{sS}\ \isavar{x}{\isacharparenright}{\kern0pt}{\isacharsemicolon}{\kern0pt}\ \isavar{ent}\ \isavar{{\isasymDelta}}\ {\isacharparenleft}{\kern0pt}\isavar{sS}\ \isavar{y}{\isacharparenright}{\kern0pt}{\isacharsemicolon}{\kern0pt}\ \isavar{ent}\ \isavar{{\isasymDelta}}\ {\isacharparenleft}{\kern0pt}\isavar{sS}\ \isavar{f}{\isacharparenright}{\kern0pt}{\isasymrbrakk}\ {\isasymLongrightarrow}\ \isavar{ent}\ \isavar{{\isasymDelta}}\ {\isacharparenleft}{\kern0pt}\isavar{sMem}\ \isavar{y}\ {\isacharparenleft}{\kern0pt}\isaconst{gml{\isacharunderscore}{\kern0pt}pib{\isachardot}{\kern0pt}gml{\isacharunderscore}{\kern0pt}uu}\ \isavar{sUni}\ \isavar{f}{\isacharparenright}{\kern0pt}{\isacharparenright}{\kern0pt}}%
}%
\SNIP{Hybrids-Paper-Statements:thm:gml-vn-irr+1-0}{%
\isakeywordONE{thm}\isamarkupfalse%
\ gml{\isacharunderscore}{\kern0pt}vn{\isacharunderscore}{\kern0pt}irr%
\isanewline%
}%
\SNIP{Hybrids-Paper-Statements:thm:gml-vn-irr+1-1}{%
\isa{{\isasymlbrakk}\isaconst{gml{\isacharunderscore}{\kern0pt}pib}\ \isavar{sS}\ \isavar{sEq}\ \isavar{sMem}\ \isavar{sAll}\ \isavar{W}\ \isavar{HS}\ \isavar{ent}\ \isavar{sEmp}\ \isavar{sPair}\ \isavar{sUni}\ \isavar{sPow}\ \isavar{sSep}\ \isavar{sRep}{\isacharsemicolon}{\kern0pt}\ \isavar{j}\ {\isasymle}\ \isavar{k}{\isacharsemicolon}{\kern0pt}\ \isaconst{wfcW}\ \isavar{W}\ \isavar{{\isasymDelta}}{\isasymrbrakk}\ {\isasymLongrightarrow}\ \isavar{ent}\ \isavar{{\isasymDelta}}\ {\isacharparenleft}{\kern0pt}\isactrlbold {\isasymnot}\isavar{sMem}\ {\isacharparenleft}{\kern0pt}\isaconst{gml{\isacharunderscore}{\kern0pt}pib{\isachardot}{\kern0pt}gml{\isacharunderscore}{\kern0pt}vn}\ \isavar{sEmp}\ \isavar{sPair}\ \isavar{sUni}\ \isavar{k}{\isacharparenright}{\kern0pt}\ {\isacharparenleft}{\kern0pt}\isaconst{gml{\isacharunderscore}{\kern0pt}pib{\isachardot}{\kern0pt}gml{\isacharunderscore}{\kern0pt}vn}\ \isavar{sEmp}\ \isavar{sPair}\ \isavar{sUni}\ \isavar{j}{\isacharparenright}{\kern0pt}{\isacharparenright}{\kern0pt}}%
}%
\SNIP{Hybrids-Paper-Statements:thm:gml-vn-mem+1-0}{%
\isakeywordONE{thm}\isamarkupfalse%
\ gml{\isacharunderscore}{\kern0pt}vn{\isacharunderscore}{\kern0pt}mem%
\isanewline%
}%
\SNIP{Hybrids-Paper-Statements:thm:gml-vn-mem+1-1}{%
\isa{{\isasymlbrakk}\isaconst{gml{\isacharunderscore}{\kern0pt}pib}\ \isavar{sS}\ \isavar{sEq}\ \isavar{sMem}\ \isavar{sAll}\ \isavar{W}\ \isavar{HS}\ \isavar{ent}\ \isavar{sEmp}\ \isavar{sPair}\ \isavar{sUni}\ \isavar{sPow}\ \isavar{sSep}\ \isavar{sRep}{\isacharsemicolon}{\kern0pt}\ \isavar{m}\ {\isacharless}{\kern0pt}\ \isavar{k}{\isasymrbrakk}\ {\isasymLongrightarrow}\ \isavar{ent}\ \isavar{{\isasymDelta}}\ {\isacharparenleft}{\kern0pt}\isavar{sMem}\ {\isacharparenleft}{\kern0pt}\isaconst{gml{\isacharunderscore}{\kern0pt}pib{\isachardot}{\kern0pt}gml{\isacharunderscore}{\kern0pt}vn}\ \isavar{sEmp}\ \isavar{sPair}\ \isavar{sUni}\ \isavar{m}{\isacharparenright}{\kern0pt}\ {\isacharparenleft}{\kern0pt}\isaconst{gml{\isacharunderscore}{\kern0pt}pib{\isachardot}{\kern0pt}gml{\isacharunderscore}{\kern0pt}vn}\ \isavar{sEmp}\ \isavar{sPair}\ \isavar{sUni}\ \isavar{k}{\isacharparenright}{\kern0pt}{\isacharparenright}{\kern0pt}}%
}%
\SNIP{Hybrids-Paper-Statements:thm:gml-vn-ne+1-0}{%
\isakeywordONE{thm}\isamarkupfalse%
\ gml{\isacharunderscore}{\kern0pt}vn{\isacharunderscore}{\kern0pt}ne%
\isanewline%
}%
\SNIP{Hybrids-Paper-Statements:thm:gml-vn-ne+1-1}{%
\isa{{\isasymlbrakk}\isaconst{gml{\isacharunderscore}{\kern0pt}pib}\ \isavar{sS}\ \isavar{sEq}\ \isavar{sMem}\ \isavar{sAll}\ \isavar{W}\ \isavar{HS}\ \isavar{ent}\ \isavar{sEmp}\ \isavar{sPair}\ \isavar{sUni}\ \isavar{sPow}\ \isavar{sSep}\ \isavar{sRep}{\isacharsemicolon}{\kern0pt}\ \isavar{m}\ {\isasymnoteq}\ \isavar{m{\isacharprime}{\kern0pt}}{\isacharsemicolon}{\kern0pt}\ \isaconst{wfcW}\ \isavar{W}\ \isavar{{\isasymDelta}}{\isasymrbrakk}\ {\isasymLongrightarrow}\ \isavar{ent}\ \isavar{{\isasymDelta}}\ {\isacharparenleft}{\kern0pt}\isactrlbold {\isasymnot}\isavar{sEq}\ {\isacharparenleft}{\kern0pt}\isaconst{gml{\isacharunderscore}{\kern0pt}pib{\isachardot}{\kern0pt}gml{\isacharunderscore}{\kern0pt}vn}\ \isavar{sEmp}\ \isavar{sPair}\ \isavar{sUni}\ \isavar{m}{\isacharparenright}{\kern0pt}\ {\isacharparenleft}{\kern0pt}\isaconst{gml{\isacharunderscore}{\kern0pt}pib{\isachardot}{\kern0pt}gml{\isacharunderscore}{\kern0pt}vn}\ \isavar{sEmp}\ \isavar{sPair}\ \isavar{sUni}\ \isavar{m{\isacharprime}{\kern0pt}}{\isacharparenright}{\kern0pt}{\isacharparenright}{\kern0pt}}%
}%
\SNIP{Hybrids-Paper-Statements:thm:gmt-prj-tup+1-0}{%
\isakeywordONE{thm}\isamarkupfalse%
\ gmt{\isacharunderscore}{\kern0pt}prj{\isacharunderscore}{\kern0pt}tup%
\isanewline%
}%
\SNIP{Hybrids-Paper-Statements:thm:gmt-prj-tup+1-1}{%
\isa{{\isasymlbrakk}\isaconst{gml{\isacharunderscore}{\kern0pt}pib}\ \isavar{sS}\ \isavar{sEq}\ \isavar{sMem}\ \isavar{sAll}\ \isavar{W}\ \isavar{HS}\ \isavar{ent}\ \isavar{sEmp}\ \isavar{sPair}\ \isavar{sUni}\ \isavar{sPow}\ \isavar{sSep}\ \isavar{sRep}{\isacharsemicolon}{\kern0pt}\ \isaconst{wfcW}\ \isavar{W}\ \isavar{{\isasymDelta}}{\isacharsemicolon}{\kern0pt}\ {\isasymforall}\isabound{i}{\isacharless}{\kern0pt}\isaconst{length}\ \isavar{xs}{\isachardot}{\kern0pt}\ \isavar{ent}\ \isavar{{\isasymDelta}}\ {\isacharparenleft}{\kern0pt}\isavar{sS}\ {\isacharparenleft}{\kern0pt}\isavar{xs}\ {\isacharbang}{\kern0pt}\ \isabound{i}{\isacharparenright}{\kern0pt}{\isacharparenright}{\kern0pt}{\isacharsemicolon}{\kern0pt}\ \isavar{k}\ {\isacharless}{\kern0pt}\ \isaconst{length}\ \isavar{xs}{\isasymrbrakk}\ {\isasymLongrightarrow}\ \isavar{ent}\ \isavar{{\isasymDelta}}\ {\isacharparenleft}{\kern0pt}\isavar{sEq}\ {\isacharparenleft}{\kern0pt}\isaconst{gml{\isacharunderscore}{\kern0pt}pib{\isachardot}{\kern0pt}gmt{\isacharunderscore}{\kern0pt}prj}\ \isavar{sEq}\ \isavar{sMem}\ \isavar{sPair}\ \isavar{sUni}\ \isavar{sSep}\ \isavar{k}\ {\isacharparenleft}{\kern0pt}\isaconst{gml{\isacharunderscore}{\kern0pt}pib{\isachardot}{\kern0pt}gmt{\isacharunderscore}{\kern0pt}tup}\ \isavar{sEmp}\ \isavar{sPair}\ \isavar{xs}{\isacharparenright}{\kern0pt}{\isacharparenright}{\kern0pt}\ {\isacharparenleft}{\kern0pt}\isavar{xs}\ {\isacharbang}{\kern0pt}\ \isavar{k}{\isacharparenright}{\kern0pt}{\isacharparenright}{\kern0pt}}%
}%
\SNIP{Hybrids-Paper-Statements:thm:gtg-A-Q+1-0}{%
\isakeywordONE{thm}\isamarkupfalse%
\ gtg{\isacharunderscore}{\kern0pt}A{\isacharunderscore}{\kern0pt}Q%
\isanewline%
}%
\SNIP{Hybrids-Paper-Statements:thm:gtg-A-Q+1-1}{%
\isa{{\isasymlbrakk}\isaconst{gml{\isacharunderscore}{\kern0pt}pib}\ \isavar{sS}\ \isavar{sEq}\ \isavar{sMem}\ \isavar{sAll}\ \isavar{W}\ \isavar{HS}\ \isavar{ent}\ \isavar{sEmp}\ \isavar{sPair}\ \isavar{sUni}\ \isavar{sPow}\ \isavar{sSep}\ \isavar{sRep}{\isacharsemicolon}{\kern0pt}\ \isaconst{wfcW}\ \isavar{W}\ \isavar{{\isasymGamma}}{\isacharsemicolon}{\kern0pt}\ \isavar{ent}\ \isavar{{\isasymGamma}}\ {\isacharparenleft}{\kern0pt}\isaconst{gset{\isacharunderscore}{\kern0pt}ops{\isachardot}{\kern0pt}gtg{\isacharunderscore}{\kern0pt}A}\ \isavar{sEq}\ \isavar{sMem}\ \isavar{sAll}{\isacharparenright}{\kern0pt}{\isacharsemicolon}{\kern0pt}\ \isavar{ent}\ \isavar{{\isasymGamma}}\ {\isacharparenleft}{\kern0pt}\isavar{sS}\ \isavar{u}{\isacharparenright}{\kern0pt}{\isacharsemicolon}{\kern0pt}\ \isavar{ent}\ \isavar{{\isasymGamma}}\ {\isacharparenleft}{\kern0pt}\isaconst{gset{\isacharunderscore}{\kern0pt}ops{\isachardot}{\kern0pt}gml{\isacharunderscore}{\kern0pt}Univ{\isadigit{0}}}\ \isavar{sEq}\ \isavar{sMem}\ \isavar{sAll}\ \isavar{u}{\isacharparenright}{\kern0pt}{\isasymrbrakk}\ {\isasymLongrightarrow}\ \isavar{ent}\ \isavar{{\isasymGamma}}\ {\isacharparenleft}{\kern0pt}\isaconst{gset{\isacharunderscore}{\kern0pt}ops{\isachardot}{\kern0pt}gtg{\isacharunderscore}{\kern0pt}Q}\ \isavar{sEq}\ \isavar{sMem}\ \isavar{sAll}\ \isavar{k}\ \isavar{u}{\isacharparenright}{\kern0pt}}%
}%
\SNIP{Hybrids-Paper-Statements:thm:gtg-Q-mono+1-0}{%
\isakeywordONE{thm}\isamarkupfalse%
\ gtg{\isacharunderscore}{\kern0pt}Q{\isacharunderscore}{\kern0pt}mono%
\isanewline%
}%
\SNIP{Hybrids-Paper-Statements:thm:gtg-Q-mono+1-1}{%
\isa{{\isasymlbrakk}\isaconst{gml{\isacharunderscore}{\kern0pt}pib}\ \isavar{sS}\ \isavar{sEq}\ \isavar{sMem}\ \isavar{sAll}\ \isavar{W}\ \isavar{HS}\ \isavar{ent}\ \isavar{sEmp}\ \isavar{sPair}\ \isavar{sUni}\ \isavar{sPow}\ \isavar{sSep}\ \isavar{sRep}{\isacharsemicolon}{\kern0pt}\ \isaconst{wfcW}\ \isavar{W}\ \isavar{{\isasymGamma}}{\isacharsemicolon}{\kern0pt}\ \isavar{j}\ {\isasymle}\ \isavar{k}{\isacharsemicolon}{\kern0pt}\ \isavar{ent}\ \isavar{{\isasymGamma}}\ {\isacharparenleft}{\kern0pt}\isaconst{gset{\isacharunderscore}{\kern0pt}ops{\isachardot}{\kern0pt}gtg{\isacharunderscore}{\kern0pt}Q}\ \isavar{sEq}\ \isavar{sMem}\ \isavar{sAll}\ \isavar{k}\ \isavar{u}{\isacharparenright}{\kern0pt}{\isasymrbrakk}\ {\isasymLongrightarrow}\ \isavar{ent}\ \isavar{{\isasymGamma}}\ {\isacharparenleft}{\kern0pt}\isaconst{gset{\isacharunderscore}{\kern0pt}ops{\isachardot}{\kern0pt}gtg{\isacharunderscore}{\kern0pt}Q}\ \isavar{sEq}\ \isavar{sMem}\ \isavar{sAll}\ \isavar{j}\ \isavar{u}{\isacharparenright}{\kern0pt}}%
}%
\SNIP{Hybrids-Paper-Statements:thm:gtg-R-allE+1-0}{%
\isakeywordONE{thm}\isamarkupfalse%
\ gtg{\isacharunderscore}{\kern0pt}R{\isacharunderscore}{\kern0pt}allE%
\isanewline%
}%
\SNIP{Hybrids-Paper-Statements:thm:gtg-R-allE+1-1}{%
\isa{{\isasymlbrakk}\isaconst{gml{\isacharunderscore}{\kern0pt}pib}\ \isavar{sS}\ \isavar{sEq}\ \isavar{sMem}\ \isavar{sAll}\ \isavar{W}\ \isavar{HS}\ \isavar{ent}\ \isavar{sEmp}\ \isavar{sPair}\ \isavar{sUni}\ \isavar{sPow}\ \isavar{sSep}\ \isavar{sRep}{\isacharsemicolon}{\kern0pt}\ \isavar{ent}\ \isavar{{\isasymDelta}}\ {\isacharparenleft}{\kern0pt}\isaconst{gset{\isacharunderscore}{\kern0pt}ops{\isachardot}{\kern0pt}gtg{\isacharunderscore}{\kern0pt}R}\ \isavar{sEq}\ \isavar{sMem}\ \isavar{sAll}\ \isavar{K}\ \isavar{{\isasymsigma}}\ {\isacharparenleft}{\kern0pt}\isaconst{trm{\isacharunderscore}{\kern0pt}all{\isacharunderscore}{\kern0pt}prim{\isachardot}{\kern0pt}trmAll}\ {\isadigit{1}}{\isadigit{1}}\ \isavar{a}{\isacharparenright}{\kern0pt}{\isacharparenright}{\kern0pt}{\isacharsemicolon}{\kern0pt}\ \isavar{ent}\ \isavar{{\isasymDelta}}\ {\isacharparenleft}{\kern0pt}\isavar{sS}\ \isavar{x}{\isacharparenright}{\kern0pt}{\isacharsemicolon}{\kern0pt}\ \isavar{ent}\ \isavar{{\isasymDelta}}\ {\isacharparenleft}{\kern0pt}\isavar{sMem}\ \isavar{x}\ {\isacharparenleft}{\kern0pt}\isavar{{\isasymsigma}}\ \isavar{K}{\isacharparenright}{\kern0pt}{\isacharparenright}{\kern0pt}{\isasymrbrakk}\ {\isasymLongrightarrow}\ \isavar{ent}\ \isavar{{\isasymDelta}}\ {\isacharparenleft}{\kern0pt}\isaconst{gset{\isacharunderscore}{\kern0pt}ops{\isachardot}{\kern0pt}gtg{\isacharunderscore}{\kern0pt}R}\ \isavar{sEq}\ \isavar{sMem}\ \isavar{sAll}\ {\isacharparenleft}{\kern0pt}\isaconst{Suc}\ \isavar{K}{\isacharparenright}{\kern0pt}\ {\isacharparenleft}{\kern0pt}\isaconst{case{\isacharunderscore}{\kern0pt}nat}\ \isavar{x}\ \isavar{{\isasymsigma}}{\isacharparenright}{\kern0pt}\ \isavar{a}{\isacharparenright}{\kern0pt}}%
}%
\SNIP{Hybrids-Paper-Statements:thm:gtg-R-allI+1-0}{%
\isakeywordONE{thm}\isamarkupfalse%
\ gtg{\isacharunderscore}{\kern0pt}R{\isacharunderscore}{\kern0pt}allI%
\isanewline%
}%
\SNIP{Hybrids-Paper-Statements:thm:gtg-R-allI+1-1}{%
\isa{{\isasymlbrakk}\isaconst{gml{\isacharunderscore}{\kern0pt}pib}\ \isavar{sS}\ \isavar{sEq}\ \isavar{sMem}\ \isavar{sAll}\ \isavar{W}\ \isavar{HS}\ \isavar{ent}\ \isavar{sEmp}\ \isavar{sPair}\ \isavar{sUni}\ \isavar{sPow}\ \isavar{sSep}\ \isavar{sRep}{\isacharsemicolon}{\kern0pt}\ \isaconst{wfcW}\ \isavar{W}\ \isavar{{\isasymDelta}}{\isacharsemicolon}{\kern0pt}\ \isavar{ent}\ \isavar{{\isasymDelta}}\ {\isacharparenleft}{\kern0pt}\isavar{sS}\ {\isacharparenleft}{\kern0pt}\isavar{{\isasymsigma}}\ \isavar{K}{\isacharparenright}{\kern0pt}{\isacharparenright}{\kern0pt}{\isacharsemicolon}{\kern0pt}\ {\isasymAnd}\isabound{i}{\isachardot}{\kern0pt}\ \isavar{W}\ {\isacharparenleft}{\kern0pt}\isavar{{\isasymsigma}}\ \isabound{i}{\isacharparenright}{\kern0pt}{\isacharsemicolon}{\kern0pt}\ {\isasymAnd}\isabound{{\isasymDelta}{\isacharprime}{\kern0pt}}\ \isabound{x}{\isachardot}{\kern0pt}\ {\isasymlbrakk}\isaconst{wfcW}\ \isavar{W}\ \isabound{{\isasymDelta}{\isacharprime}{\kern0pt}}{\isacharsemicolon}{\kern0pt}\ {\isasymAnd}\isabound{{\isasymphi}}{\isachardot}{\kern0pt}\ \isavar{ent}\ \isavar{{\isasymDelta}}\ \isabound{{\isasymphi}}\ {\isasymLongrightarrow}\ \isavar{ent}\ \isabound{{\isasymDelta}{\isacharprime}{\kern0pt}}\ \isabound{{\isasymphi}}{\isacharsemicolon}{\kern0pt}\ \isavar{ent}\ \isabound{{\isasymDelta}{\isacharprime}{\kern0pt}}\ {\isacharparenleft}{\kern0pt}\isavar{sS}\ \isabound{x}{\isacharparenright}{\kern0pt}{\isacharsemicolon}{\kern0pt}\ \isavar{ent}\ \isabound{{\isasymDelta}{\isacharprime}{\kern0pt}}\ {\isacharparenleft}{\kern0pt}\isavar{sMem}\ \isabound{x}\ {\isacharparenleft}{\kern0pt}\isavar{{\isasymsigma}}\ \isavar{K}{\isacharparenright}{\kern0pt}{\isacharparenright}{\kern0pt}{\isasymrbrakk}\ {\isasymLongrightarrow}\ \isavar{ent}\ \isabound{{\isasymDelta}{\isacharprime}{\kern0pt}}\ {\isacharparenleft}{\kern0pt}\isaconst{gset{\isacharunderscore}{\kern0pt}ops{\isachardot}{\kern0pt}gtg{\isacharunderscore}{\kern0pt}R}\ \isavar{sEq}\ \isavar{sMem}\ \isavar{sAll}\ {\isacharparenleft}{\kern0pt}\isaconst{Suc}\ \isavar{K}{\isacharparenright}{\kern0pt}\ {\isacharparenleft}{\kern0pt}\isaconst{case{\isacharunderscore}{\kern0pt}nat}\ \isabound{x}\ \isavar{{\isasymsigma}}{\isacharparenright}{\kern0pt}\ \isavar{a}{\isacharparenright}{\kern0pt}{\isasymrbrakk}\ {\isasymLongrightarrow}\ \isavar{ent}\ \isavar{{\isasymDelta}}\ {\isacharparenleft}{\kern0pt}\isaconst{gset{\isacharunderscore}{\kern0pt}ops{\isachardot}{\kern0pt}gtg{\isacharunderscore}{\kern0pt}R}\ \isavar{sEq}\ \isavar{sMem}\ \isavar{sAll}\ \isavar{K}\ \isavar{{\isasymsigma}}\ {\isacharparenleft}{\kern0pt}\isaconst{trm{\isacharunderscore}{\kern0pt}all{\isacharunderscore}{\kern0pt}prim{\isachardot}{\kern0pt}trmAll}\ {\isadigit{1}}{\isadigit{1}}\ \isavar{a}{\isacharparenright}{\kern0pt}{\isacharparenright}{\kern0pt}}%
}%
\SNIP{Hybrids-Paper-Statements:thm:gtg-R-cPr+1-0}{%
\isakeywordONE{thm}\isamarkupfalse%
\ gtg{\isacharunderscore}{\kern0pt}R{\isacharunderscore}{\kern0pt}cPr%
\isanewline%
}%
\SNIP{Hybrids-Paper-Statements:thm:gtg-R-cPr+1-1}{%
\isa{{\isasymlbrakk}\isaconst{gml{\isacharunderscore}{\kern0pt}pib}\ \isavar{sS}\ \isavar{sEq}\ \isavar{sMem}\ \isavar{sAll}\ \isavar{W}\ \isavar{HS}\ \isavar{ent}\ \isavar{sEmp}\ \isavar{sPair}\ \isavar{sUni}\ \isavar{sPow}\ \isavar{sSep}\ \isavar{sRep}{\isacharsemicolon}{\kern0pt}\ \isaconst{wfcW}\ \isavar{W}\ \isavar{{\isasymDelta}}{\isacharsemicolon}{\kern0pt}\ \isavar{ent}\ \isavar{{\isasymDelta}}\ {\isacharparenleft}{\kern0pt}\isavar{sS}\ {\isacharparenleft}{\kern0pt}\isavar{{\isasymtau}}\ \isavar{k}{\isacharparenright}{\kern0pt}{\isacharparenright}{\kern0pt}{\isacharsemicolon}{\kern0pt}\ \isavar{ent}\ \isavar{{\isasymDelta}}\ {\isacharparenleft}{\kern0pt}\isaconst{gset{\isacharunderscore}{\kern0pt}ops{\isachardot}{\kern0pt}gml{\isacharunderscore}{\kern0pt}uTr}\ \isavar{sMem}\ \isavar{sAll}\ {\isacharparenleft}{\kern0pt}\isavar{{\isasymtau}}\ \isavar{k}{\isacharparenright}{\kern0pt}{\isacharparenright}{\kern0pt}{\isacharsemicolon}{\kern0pt}\ \isavar{ent}\ \isavar{{\isasymDelta}}\ {\isacharparenleft}{\kern0pt}\isavar{sMem}\ {\isacharparenleft}{\kern0pt}\isavar{{\isasymtau}}\ {\isadigit{0}}{\isacharparenright}{\kern0pt}\ {\isacharparenleft}{\kern0pt}\isavar{{\isasymtau}}\ \isavar{k}{\isacharparenright}{\kern0pt}{\isacharparenright}{\kern0pt}{\isacharsemicolon}{\kern0pt}\ \isavar{ent}\ \isavar{{\isasymDelta}}\ {\isacharparenleft}{\kern0pt}\isavar{sMem}\ {\isacharparenleft}{\kern0pt}\isavar{{\isasymtau}}\ {\isacharparenleft}{\kern0pt}\isaconst{Suc}\ {\isadigit{0}}{\isacharparenright}{\kern0pt}{\isacharparenright}{\kern0pt}\ {\isacharparenleft}{\kern0pt}\isavar{{\isasymtau}}\ \isavar{k}{\isacharparenright}{\kern0pt}{\isacharparenright}{\kern0pt}{\isacharsemicolon}{\kern0pt}\ \isavar{ent}\ \isavar{{\isasymDelta}}\ {\isacharparenleft}{\kern0pt}\isavar{sMem}\ {\isacharparenleft}{\kern0pt}\isavar{{\isasymtau}}\ {\isadigit{2}}{\isacharparenright}{\kern0pt}\ {\isacharparenleft}{\kern0pt}\isavar{{\isasymtau}}\ \isavar{k}{\isacharparenright}{\kern0pt}{\isacharparenright}{\kern0pt}{\isasymrbrakk}\ {\isasymLongrightarrow}\ \isavar{ent}\ \isavar{{\isasymDelta}}\ {\isacharparenleft}{\kern0pt}\isaconst{gset{\isacharunderscore}{\kern0pt}ops{\isachardot}{\kern0pt}gtg{\isacharunderscore}{\kern0pt}R}\ \isavar{sEq}\ \isavar{sMem}\ \isavar{sAll}\ \isavar{k}\ \isavar{{\isasymtau}}\ {\isacharparenleft}{\kern0pt}\isaconst{gtg{\isacharunderscore}{\kern0pt}cPr}\ {\isacharparenleft}{\kern0pt}\isaconst{trmVar}\ {\isadigit{2}}{\isacharparenright}{\kern0pt}\ {\isacharparenleft}{\kern0pt}\isaconst{trmVar}\ {\isadigit{1}}{\isacharparenright}{\kern0pt}\ \isactrlbold v\isactrlsub {\isadigit{0}}{\isacharparenright}{\kern0pt}{\isacharparenright}{\kern0pt}\ {\isacharequal}{\kern0pt}\ \isavar{ent}\ \isavar{{\isasymDelta}}\ {\isacharparenleft}{\kern0pt}\isaconst{gset{\isacharunderscore}{\kern0pt}ops{\isachardot}{\kern0pt}gml{\isacharunderscore}{\kern0pt}uPr}\ \isavar{sEq}\ \isavar{sMem}\ \isavar{sAll}\ {\isacharparenleft}{\kern0pt}\isavar{{\isasymtau}}\ {\isadigit{2}}{\isacharparenright}{\kern0pt}\ {\isacharparenleft}{\kern0pt}\isavar{{\isasymtau}}\ {\isacharparenleft}{\kern0pt}\isaconst{Suc}\ {\isadigit{0}}{\isacharparenright}{\kern0pt}{\isacharparenright}{\kern0pt}\ {\isacharparenleft}{\kern0pt}\isavar{{\isasymtau}}\ {\isadigit{0}}{\isacharparenright}{\kern0pt}{\isacharparenright}{\kern0pt}}%
}%
\SNIP{Hybrids-Paper-Statements:thm:gtg-R-closed-gzms+1-0}{%
\isakeywordONE{thm}\isamarkupfalse%
\ gtg{\isacharunderscore}{\kern0pt}R{\isacharunderscore}{\kern0pt}closed{\isacharunderscore}{\kern0pt}gzms%
\isanewline%
}%
\SNIP{Hybrids-Paper-Statements:thm:gtg-R-closed-gzms+1-1}{%
\isa{{\isasymlbrakk}\isaconst{gml{\isacharunderscore}{\kern0pt}pib}\ \isavar{sS}\ \isavar{sEq}\ \isavar{sMem}\ \isavar{sAll}\ \isavar{W}\ \isavar{HS}\ \isavar{ent}\ \isavar{sEmp}\ \isavar{sPair}\ \isavar{sUni}\ \isavar{sPow}\ \isavar{sSep}\ \isavar{sRep}{\isacharsemicolon}{\kern0pt}\ \isaconst{Syntax{\isacharunderscore}{\kern0pt}Term{\isachardot}{\kern0pt}closed}\ \isavar{{\isasymphi}}{\isacharsemicolon}{\kern0pt}\ \isaconst{zf{\isacharunderscore}{\kern0pt}syntax{\isachardot}{\kern0pt}zz{\isacharunderscore}{\kern0pt}zwf}\ {\isasymlbrace}\isaconst{roNot}{\isasymrbrace}\ {\isasymlbrace}\isaconst{roOr}{\isasymrbrace}\ {\isasymlbrace}\isaconst{roEq}{\isasymrbrace}\ {\isadigit{1}}{\isadigit{0}}\ {\isadigit{1}}{\isadigit{1}}\ \isavar{{\isasymphi}}{\isasymrbrakk}\ {\isasymLongrightarrow}\ \isaconst{gset{\isacharunderscore}{\kern0pt}ops{\isachardot}{\kern0pt}gtg{\isacharunderscore}{\kern0pt}R}\ \isavar{sEq}\ \isavar{sMem}\ \isavar{sAll}\ {\isadigit{0}}\ {\isacharparenleft}{\kern0pt}{\isasymlambda}{\isacharunderscore}{\kern0pt}{\isachardot}{\kern0pt}\ \isavar{V}{\isacharparenright}{\kern0pt}\ \isavar{{\isasymphi}}\ {\isacharequal}{\kern0pt}\ \isaconst{gzms}\ {\isacharbrackleft}{\kern0pt}\isavar{V}{\isacharbrackright}{\kern0pt}\ {\isasymdownharpoonleft}\ \isaconst{gset{\isacharunderscore}{\kern0pt}ops{\isachardot}{\kern0pt}gz{\isacharunderscore}{\kern0pt}tr}\ \isavar{sEq}\ \isavar{sMem}\ \isavar{sAll}\ {\isacharparenleft}{\kern0pt}\isaconst{gtg{\isacharunderscore}{\kern0pt}rz}\ {\isadigit{0}}\ \isavar{{\isasymphi}}{\isacharparenright}{\kern0pt}}%
}%
\SNIP{Hybrids-Paper-Statements:thm:gtg-R-dec+1-0}{%
\isakeywordONE{thm}\isamarkupfalse%
\ gtg{\isacharunderscore}{\kern0pt}R{\isacharunderscore}{\kern0pt}dec%
\isanewline%
}%
\SNIP{Hybrids-Paper-Statements:thm:gtg-R-dec+1-1}{%
\isa{{\isasymlbrakk}\isaconst{gml{\isacharunderscore}{\kern0pt}pib}\ \isavar{sS}\ \isavar{sEq}\ \isavar{sMem}\ \isavar{sAll}\ \isavar{W}\ \isavar{HS}\ \isavar{ent}\ \isavar{sEmp}\ \isavar{sPair}\ \isavar{sUni}\ \isavar{sPow}\ \isavar{sSep}\ \isavar{sRep}{\isacharsemicolon}{\kern0pt}\ \isaconst{zf{\isacharunderscore}{\kern0pt}syntax{\isachardot}{\kern0pt}zz{\isacharunderscore}{\kern0pt}zwf}\ {\isasymlbrace}\isaconst{roNot}{\isasymrbrace}\ {\isasymlbrace}\isaconst{roOr}{\isasymrbrace}\ {\isasymlbrace}\isaconst{roEq}{\isasymrbrace}\ {\isadigit{1}}{\isadigit{0}}\ {\isadigit{1}}{\isadigit{1}}\ \isavar{{\isasymphi}}{\isacharsemicolon}{\kern0pt}\ \isaconst{wfcW}\ \isavar{W}\ \isavar{{\isasymDelta}}{\isacharsemicolon}{\kern0pt}\ {\isasymAnd}\isabound{i}{\isachardot}{\kern0pt}\ \isavar{ent}\ \isavar{{\isasymDelta}}\ {\isacharparenleft}{\kern0pt}\isavar{sS}\ {\isacharparenleft}{\kern0pt}\isavar{{\isasymsigma}}\ \isabound{i}{\isacharparenright}{\kern0pt}{\isacharparenright}{\kern0pt}{\isasymrbrakk}\ {\isasymLongrightarrow}\ \isavar{ent}\ \isavar{{\isasymDelta}}\ {\isacharparenleft}{\kern0pt}\isaconst{gset{\isacharunderscore}{\kern0pt}ops{\isachardot}{\kern0pt}gtg{\isacharunderscore}{\kern0pt}R}\ \isavar{sEq}\ \isavar{sMem}\ \isavar{sAll}\ \isavar{K}\ \isavar{{\isasymsigma}}\ \isavar{{\isasymphi}}\ \isactrlbold B{\isacharparenright}{\kern0pt}}%
}%
\SNIP{Hybrids-Paper-Statements:thm:gtg-R-exE+1-0}{%
\isakeywordONE{thm}\isamarkupfalse%
\ gtg{\isacharunderscore}{\kern0pt}R{\isacharunderscore}{\kern0pt}exE%
\isanewline%
}%
\SNIP{Hybrids-Paper-Statements:thm:gtg-R-exE+1-1}{%
\isa{{\isasymlbrakk}\isaconst{gml{\isacharunderscore}{\kern0pt}pib}\ \isavar{sS}\ \isavar{sEq}\ \isavar{sMem}\ \isavar{sAll}\ \isavar{W}\ \isavar{HS}\ \isavar{ent}\ \isavar{sEmp}\ \isavar{sPair}\ \isavar{sUni}\ \isavar{sPow}\ \isavar{sSep}\ \isavar{sRep}{\isacharsemicolon}{\kern0pt}\ \isaconst{wfcW}\ \isavar{W}\ \isavar{{\isasymDelta}}{\isacharsemicolon}{\kern0pt}\ \isavar{ent}\ \isavar{{\isasymDelta}}\ {\isacharparenleft}{\kern0pt}\isaconst{gset{\isacharunderscore}{\kern0pt}ops{\isachardot}{\kern0pt}gtg{\isacharunderscore}{\kern0pt}R}\ \isavar{sEq}\ \isavar{sMem}\ \isavar{sAll}\ \isavar{K}\ \isavar{{\isasymsigma}}\ {\isacharparenleft}{\kern0pt}\isactrlbold {\isasymnot}\isaconst{trm{\isacharunderscore}{\kern0pt}all{\isacharunderscore}{\kern0pt}prim{\isachardot}{\kern0pt}trmAll}\ {\isadigit{1}}{\isadigit{1}}\ {\isacharparenleft}{\kern0pt}\isactrlbold {\isasymnot}\isavar{a}{\isacharparenright}{\kern0pt}{\isacharparenright}{\kern0pt}{\isacharparenright}{\kern0pt}{\isacharsemicolon}{\kern0pt}\ {\isasymAnd}\isabound{{\isasymDelta}{\isacharprime}{\kern0pt}}\ \isabound{x}{\isachardot}{\kern0pt}\ {\isasymlbrakk}\isaconst{wfcW}\ \isavar{W}\ \isabound{{\isasymDelta}{\isacharprime}{\kern0pt}}{\isacharsemicolon}{\kern0pt}\ {\isasymAnd}\isabound{{\isasymphi}}{\isachardot}{\kern0pt}\ \isavar{ent}\ \isavar{{\isasymDelta}}\ \isabound{{\isasymphi}}\ {\isasymLongrightarrow}\ \isavar{ent}\ \isabound{{\isasymDelta}{\isacharprime}{\kern0pt}}\ \isabound{{\isasymphi}}{\isacharsemicolon}{\kern0pt}\ \isavar{ent}\ \isabound{{\isasymDelta}{\isacharprime}{\kern0pt}}\ {\isacharparenleft}{\kern0pt}\isavar{sS}\ \isabound{x}{\isacharparenright}{\kern0pt}{\isacharsemicolon}{\kern0pt}\ \isavar{ent}\ \isabound{{\isasymDelta}{\isacharprime}{\kern0pt}}\ {\isacharparenleft}{\kern0pt}\isavar{sMem}\ \isabound{x}\ {\isacharparenleft}{\kern0pt}\isavar{{\isasymsigma}}\ \isavar{K}{\isacharparenright}{\kern0pt}{\isacharparenright}{\kern0pt}{\isacharsemicolon}{\kern0pt}\ \isavar{ent}\ \isabound{{\isasymDelta}{\isacharprime}{\kern0pt}}\ {\isacharparenleft}{\kern0pt}\isaconst{gset{\isacharunderscore}{\kern0pt}ops{\isachardot}{\kern0pt}gtg{\isacharunderscore}{\kern0pt}R}\ \isavar{sEq}\ \isavar{sMem}\ \isavar{sAll}\ {\isacharparenleft}{\kern0pt}\isaconst{Suc}\ \isavar{K}{\isacharparenright}{\kern0pt}\ {\isacharparenleft}{\kern0pt}\isaconst{case{\isacharunderscore}{\kern0pt}nat}\ \isabound{x}\ \isavar{{\isasymsigma}}{\isacharparenright}{\kern0pt}\ \isavar{a}{\isacharparenright}{\kern0pt}{\isasymrbrakk}\ {\isasymLongrightarrow}\ \isavar{ent}\ \isabound{{\isasymDelta}{\isacharprime}{\kern0pt}}\ \isavar{G}{\isasymrbrakk}\ {\isasymLongrightarrow}\ \isavar{ent}\ \isavar{{\isasymDelta}}\ \isavar{G}}%
}%
\SNIP{Hybrids-Paper-Statements:thm:gtg-R-exI+1-0}{%
\isakeywordONE{thm}\isamarkupfalse%
\ gtg{\isacharunderscore}{\kern0pt}R{\isacharunderscore}{\kern0pt}exI%
\isanewline%
}%
\SNIP{Hybrids-Paper-Statements:thm:gtg-R-exI+1-1}{%
\isa{{\isasymlbrakk}\isaconst{gml{\isacharunderscore}{\kern0pt}pib}\ \isavar{sS}\ \isavar{sEq}\ \isavar{sMem}\ \isavar{sAll}\ \isavar{W}\ \isavar{HS}\ \isavar{ent}\ \isavar{sEmp}\ \isavar{sPair}\ \isavar{sUni}\ \isavar{sPow}\ \isavar{sSep}\ \isavar{sRep}{\isacharsemicolon}{\kern0pt}\ \isavar{ent}\ \isavar{{\isasymDelta}}\ {\isacharparenleft}{\kern0pt}\isavar{sMem}\ \isavar{x}\ {\isacharparenleft}{\kern0pt}\isavar{{\isasymsigma}}\ \isavar{K}{\isacharparenright}{\kern0pt}{\isacharparenright}{\kern0pt}{\isacharsemicolon}{\kern0pt}\ \isavar{ent}\ \isavar{{\isasymDelta}}\ {\isacharparenleft}{\kern0pt}\isaconst{gset{\isacharunderscore}{\kern0pt}ops{\isachardot}{\kern0pt}gtg{\isacharunderscore}{\kern0pt}R}\ \isavar{sEq}\ \isavar{sMem}\ \isavar{sAll}\ {\isacharparenleft}{\kern0pt}\isaconst{Suc}\ \isavar{K}{\isacharparenright}{\kern0pt}\ {\isacharparenleft}{\kern0pt}\isaconst{case{\isacharunderscore}{\kern0pt}nat}\ \isavar{x}\ \isavar{{\isasymsigma}}{\isacharparenright}{\kern0pt}\ \isavar{a}{\isacharparenright}{\kern0pt}{\isacharsemicolon}{\kern0pt}\ \isavar{ent}\ \isavar{{\isasymDelta}}\ {\isacharparenleft}{\kern0pt}\isavar{sS}\ \isavar{x}{\isacharparenright}{\kern0pt}{\isasymrbrakk}\ {\isasymLongrightarrow}\ \isavar{ent}\ \isavar{{\isasymDelta}}\ {\isacharparenleft}{\kern0pt}\isaconst{gset{\isacharunderscore}{\kern0pt}ops{\isachardot}{\kern0pt}gtg{\isacharunderscore}{\kern0pt}R}\ \isavar{sEq}\ \isavar{sMem}\ \isavar{sAll}\ \isavar{K}\ \isavar{{\isasymsigma}}\ {\isacharparenleft}{\kern0pt}\isactrlbold {\isasymnot}\isaconst{trm{\isacharunderscore}{\kern0pt}all{\isacharunderscore}{\kern0pt}prim{\isachardot}{\kern0pt}trmAll}\ {\isadigit{1}}{\isadigit{1}}\ {\isacharparenleft}{\kern0pt}\isactrlbold {\isasymnot}\isavar{a}{\isacharparenright}{\kern0pt}{\isacharparenright}{\kern0pt}{\isacharparenright}{\kern0pt}}%
}%
\SNIP{Hybrids-Paper-Statements:thm:gtg-R-gzth+1-0}{%
\isakeywordONE{thm}\isamarkupfalse%
\ gtg{\isacharunderscore}{\kern0pt}R{\isacharunderscore}{\kern0pt}gzth%
\isanewline%
}%
\SNIP{Hybrids-Paper-Statements:thm:gtg-R-gzth+1-1}{%
\isa{{\isasymlbrakk}\isaconst{gml{\isacharunderscore}{\kern0pt}pib}\ \isavar{sS}\ \isavar{sEq}\ \isavar{sMem}\ \isavar{sAll}\ \isavar{W}\ \isavar{HS}\ \isavar{ent}\ \isavar{sEmp}\ \isavar{sPair}\ \isavar{sUni}\ \isavar{sPow}\ \isavar{sSep}\ \isavar{sRep}{\isacharsemicolon}{\kern0pt}\ \isaconst{zf{\isacharunderscore}{\kern0pt}syntax{\isachardot}{\kern0pt}zz{\isacharunderscore}{\kern0pt}zwf}\ {\isasymlbrace}\isaconst{roNot}{\isasymrbrace}\ {\isasymlbrace}\isaconst{roOr}{\isasymrbrace}\ {\isasymlbrace}\isaconst{roEq}{\isasymrbrace}\ {\isadigit{1}}{\isadigit{0}}\ {\isadigit{1}}{\isadigit{1}}\ \isavar{{\isasymphi}}{\isacharsemicolon}{\kern0pt}\ \isavar{dx}\ {\isacharless}{\kern0pt}\ {\isadigit{4}}{\isacharsemicolon}{\kern0pt}\ \isavar{dy}\ {\isacharless}{\kern0pt}\ {\isadigit{4}}{\isasymrbrakk}\ {\isasymLongrightarrow}\ \isaconst{gset{\isacharunderscore}{\kern0pt}ops{\isachardot}{\kern0pt}gtg{\isacharunderscore}{\kern0pt}R}\ \isavar{sEq}\ \isavar{sMem}\ \isavar{sAll}\ {\isacharparenleft}{\kern0pt}\isaconst{Suc}\ {\isacharparenleft}{\kern0pt}\isaconst{Suc}\ {\isacharparenleft}{\kern0pt}\isaconst{Suc}\ {\isacharparenleft}{\kern0pt}\isaconst{Suc}\ \isavar{K}{\isacharparenright}{\kern0pt}{\isacharparenright}{\kern0pt}{\isacharparenright}{\kern0pt}{\isacharparenright}{\kern0pt}\ {\isacharparenleft}{\kern0pt}\isaconst{case{\isacharunderscore}{\kern0pt}nat}\ \isavar{a}\ {\isacharparenleft}{\kern0pt}\isaconst{case{\isacharunderscore}{\kern0pt}nat}\ \isavar{b}\ {\isacharparenleft}{\kern0pt}\isaconst{case{\isacharunderscore}{\kern0pt}nat}\ \isavar{c}\ {\isacharparenleft}{\kern0pt}\isaconst{case{\isacharunderscore}{\kern0pt}nat}\ \isavar{d}\ \isavar{{\isasymsigma}}{\isacharparenright}{\kern0pt}{\isacharparenright}{\kern0pt}{\isacharparenright}{\kern0pt}{\isacharparenright}{\kern0pt}\ {\isacharparenleft}{\kern0pt}\isaconst{gzth}\ \isavar{dx}\ \isavar{dy}\ {\isasymdownharpoonleft}\ \isavar{{\isasymphi}}{\isacharparenright}{\kern0pt}\ {\isacharequal}{\kern0pt}\ \isaconst{gset{\isacharunderscore}{\kern0pt}ops{\isachardot}{\kern0pt}gtg{\isacharunderscore}{\kern0pt}R}\ \isavar{sEq}\ \isavar{sMem}\ \isavar{sAll}\ {\isacharparenleft}{\kern0pt}\isaconst{Suc}\ {\isacharparenleft}{\kern0pt}\isaconst{Suc}\ \isavar{K}{\isacharparenright}{\kern0pt}{\isacharparenright}{\kern0pt}\ {\isacharparenleft}{\kern0pt}\isaconst{case{\isacharunderscore}{\kern0pt}nat}\ {\isacharparenleft}{\kern0pt}case\ \isavar{dx}\ of\ {\isadigit{0}}\ {\isasymRightarrow}\ \isavar{a}\ {\isacharbar}{\kern0pt}\ \isaconst{Suc}\ {\isadigit{0}}\ {\isasymRightarrow}\ \isavar{b}\ {\isacharbar}{\kern0pt}\ \isaconst{Suc}\ {\isacharparenleft}{\kern0pt}\isaconst{Suc}\ {\isadigit{0}}{\isacharparenright}{\kern0pt}\ {\isasymRightarrow}\ \isavar{c}\ {\isacharbar}{\kern0pt}\ \isaconst{Suc}\ {\isacharparenleft}{\kern0pt}\isaconst{Suc}\ {\isacharparenleft}{\kern0pt}\isaconst{Suc}\ {\isadigit{0}}{\isacharparenright}{\kern0pt}{\isacharparenright}{\kern0pt}\ {\isasymRightarrow}\ \isavar{d}\ {\isacharbar}{\kern0pt}\ \isaconst{Suc}\ {\isacharparenleft}{\kern0pt}\isaconst{Suc}\ {\isacharparenleft}{\kern0pt}\isaconst{Suc}\ {\isacharparenleft}{\kern0pt}\isaconst{Suc}\ \isabound{xa}{\isacharparenright}{\kern0pt}{\isacharparenright}{\kern0pt}{\isacharparenright}{\kern0pt}\ {\isasymRightarrow}\ \isavar{{\isasymsigma}}\ \isabound{xa}{\isacharparenright}{\kern0pt}\ {\isacharparenleft}{\kern0pt}\isaconst{case{\isacharunderscore}{\kern0pt}nat}\ {\isacharparenleft}{\kern0pt}case\ \isavar{dy}\ of\ {\isadigit{0}}\ {\isasymRightarrow}\ \isavar{a}\ {\isacharbar}{\kern0pt}\ \isaconst{Suc}\ {\isadigit{0}}\ {\isasymRightarrow}\ \isavar{b}\ {\isacharbar}{\kern0pt}\ \isaconst{Suc}\ {\isacharparenleft}{\kern0pt}\isaconst{Suc}\ {\isadigit{0}}{\isacharparenright}{\kern0pt}\ {\isasymRightarrow}\ \isavar{c}\ {\isacharbar}{\kern0pt}\ \isaconst{Suc}\ {\isacharparenleft}{\kern0pt}\isaconst{Suc}\ {\isacharparenleft}{\kern0pt}\isaconst{Suc}\ {\isadigit{0}}{\isacharparenright}{\kern0pt}{\isacharparenright}{\kern0pt}\ {\isasymRightarrow}\ \isavar{d}\ {\isacharbar}{\kern0pt}\ \isaconst{Suc}\ {\isacharparenleft}{\kern0pt}\isaconst{Suc}\ {\isacharparenleft}{\kern0pt}\isaconst{Suc}\ {\isacharparenleft}{\kern0pt}\isaconst{Suc}\ \isabound{xa}{\isacharparenright}{\kern0pt}{\isacharparenright}{\kern0pt}{\isacharparenright}{\kern0pt}\ {\isasymRightarrow}\ \isavar{{\isasymsigma}}\ \isabound{xa}{\isacharparenright}{\kern0pt}\ \isavar{{\isasymsigma}}{\isacharparenright}{\kern0pt}{\isacharparenright}{\kern0pt}\ \isavar{{\isasymphi}}}%
}%
\SNIP{Hybrids-Paper-Statements:thm:gtg-R-leib1+1-0}{%
\isakeywordONE{thm}\isamarkupfalse%
\ gtg{\isacharunderscore}{\kern0pt}R{\isacharunderscore}{\kern0pt}leib{\isadigit{1}}%
\isanewline%
}%
\SNIP{Hybrids-Paper-Statements:thm:gtg-R-leib1+1-1}{%
\isa{{\isasymlbrakk}\isaconst{gml{\isacharunderscore}{\kern0pt}pib}\ \isavar{sS}\ \isavar{sEq}\ \isavar{sMem}\ \isavar{sAll}\ \isavar{W}\ \isavar{HS}\ \isavar{ent}\ \isavar{sEmp}\ \isavar{sPair}\ \isavar{sUni}\ \isavar{sPow}\ \isavar{sSep}\ \isavar{sRep}{\isacharsemicolon}{\kern0pt}\ \isavar{ent}\ \isavar{{\isasymDelta}}\ {\isacharparenleft}{\kern0pt}\isavar{sEq}\ \isavar{x}\ \isavar{x{\isacharprime}{\kern0pt}}{\isacharparenright}{\kern0pt}{\isacharsemicolon}{\kern0pt}\ \isavar{ent}\ \isavar{{\isasymDelta}}\ {\isacharparenleft}{\kern0pt}\isaconst{gset{\isacharunderscore}{\kern0pt}ops{\isachardot}{\kern0pt}gtg{\isacharunderscore}{\kern0pt}R}\ \isavar{sEq}\ \isavar{sMem}\ \isavar{sAll}\ \isavar{K}\ {\isacharparenleft}{\kern0pt}\isaconst{case{\isacharunderscore}{\kern0pt}nat}\ \isavar{x}\ \isavar{{\isasymsigma}}{\isacharparenright}{\kern0pt}\ \isavar{{\isasymphi}}{\isacharparenright}{\kern0pt}{\isacharsemicolon}{\kern0pt}\ {\isasymAnd}\isabound{i}{\isachardot}{\kern0pt}\ \isavar{W}\ {\isacharparenleft}{\kern0pt}\isavar{{\isasymsigma}}\ \isabound{i}{\isacharparenright}{\kern0pt}{\isasymrbrakk}\ {\isasymLongrightarrow}\ \isavar{ent}\ \isavar{{\isasymDelta}}\ {\isacharparenleft}{\kern0pt}\isaconst{gset{\isacharunderscore}{\kern0pt}ops{\isachardot}{\kern0pt}gtg{\isacharunderscore}{\kern0pt}R}\ \isavar{sEq}\ \isavar{sMem}\ \isavar{sAll}\ \isavar{K}\ {\isacharparenleft}{\kern0pt}\isaconst{case{\isacharunderscore}{\kern0pt}nat}\ \isavar{x{\isacharprime}{\kern0pt}}\ \isavar{{\isasymsigma}}{\isacharparenright}{\kern0pt}\ \isavar{{\isasymphi}}{\isacharparenright}{\kern0pt}}%
}%
\SNIP{Hybrids-Paper-Statements:thm:gtg-R-sw+1-0}{%
\isakeywordONE{thm}\isamarkupfalse%
\ gtg{\isacharunderscore}{\kern0pt}R{\isacharunderscore}{\kern0pt}sw%
\isanewline%
}%
\SNIP{Hybrids-Paper-Statements:thm:gtg-R-sw+1-1}{%
\isa{{\isasymlbrakk}\isaconst{gml{\isacharunderscore}{\kern0pt}pib}\ \isavar{sS}\ \isavar{sEq}\ \isavar{sMem}\ \isavar{sAll}\ \isavar{W}\ \isavar{HS}\ \isavar{ent}\ \isavar{sEmp}\ \isavar{sPair}\ \isavar{sUni}\ \isavar{sPow}\ \isavar{sSep}\ \isavar{sRep}{\isacharsemicolon}{\kern0pt}\ \isaconst{zf{\isacharunderscore}{\kern0pt}syntax{\isachardot}{\kern0pt}zz{\isacharunderscore}{\kern0pt}zwf}\ {\isasymlbrace}\isaconst{roNot}{\isasymrbrace}\ {\isasymlbrace}\isaconst{roOr}{\isasymrbrace}\ {\isasymlbrace}\isaconst{roEq}{\isasymrbrace}\ {\isadigit{1}}{\isadigit{0}}\ {\isadigit{1}}{\isadigit{1}}\ \isavar{{\isasymphi}}{\isasymrbrakk}\ {\isasymLongrightarrow}\ \isaconst{gset{\isacharunderscore}{\kern0pt}ops{\isachardot}{\kern0pt}gtg{\isacharunderscore}{\kern0pt}R}\ \isavar{sEq}\ \isavar{sMem}\ \isavar{sAll}\ {\isacharparenleft}{\kern0pt}\isaconst{Suc}\ {\isacharparenleft}{\kern0pt}\isaconst{Suc}\ \isavar{K}{\isacharparenright}{\kern0pt}{\isacharparenright}{\kern0pt}\ {\isacharparenleft}{\kern0pt}\isaconst{case{\isacharunderscore}{\kern0pt}nat}\ \isavar{y}\ {\isacharparenleft}{\kern0pt}\isaconst{case{\isacharunderscore}{\kern0pt}nat}\ \isavar{x}\ \isavar{{\isasymsigma}}{\isacharparenright}{\kern0pt}{\isacharparenright}{\kern0pt}\ {\isacharparenleft}{\kern0pt}\isaconst{gzsw}\ {\isasymdownharpoonleft}\ \isavar{{\isasymphi}}{\isacharparenright}{\kern0pt}\ {\isacharequal}{\kern0pt}\ \isaconst{gset{\isacharunderscore}{\kern0pt}ops{\isachardot}{\kern0pt}gtg{\isacharunderscore}{\kern0pt}R}\ \isavar{sEq}\ \isavar{sMem}\ \isavar{sAll}\ {\isacharparenleft}{\kern0pt}\isaconst{Suc}\ {\isacharparenleft}{\kern0pt}\isaconst{Suc}\ \isavar{K}{\isacharparenright}{\kern0pt}{\isacharparenright}{\kern0pt}\ {\isacharparenleft}{\kern0pt}\isaconst{case{\isacharunderscore}{\kern0pt}nat}\ \isavar{x}\ {\isacharparenleft}{\kern0pt}\isaconst{case{\isacharunderscore}{\kern0pt}nat}\ \isavar{y}\ \isavar{{\isasymsigma}}{\isacharparenright}{\kern0pt}{\isacharparenright}{\kern0pt}\ \isavar{{\isasymphi}}}%
}%
\SNIP{Hybrids-Paper-Statements:thm:gtg-R-zopen2+1-0}{%
\isakeywordONE{thm}\isamarkupfalse%
\ gtg{\isacharunderscore}{\kern0pt}R{\isacharunderscore}{\kern0pt}zopen{\isadigit{2}}%
\isanewline%
}%
\SNIP{Hybrids-Paper-Statements:thm:gtg-R-zopen2+1-1}{%
\isa{{\isasymlbrakk}\isaconst{gml{\isacharunderscore}{\kern0pt}pib}\ \isavar{sS}\ \isavar{sEq}\ \isavar{sMem}\ \isavar{sAll}\ \isavar{W}\ \isavar{HS}\ \isavar{ent}\ \isavar{sEmp}\ \isavar{sPair}\ \isavar{sUni}\ \isavar{sPow}\ \isavar{sSep}\ \isavar{sRep}{\isacharsemicolon}{\kern0pt}\ \isaconst{zf{\isacharunderscore}{\kern0pt}syntax{\isachardot}{\kern0pt}zz{\isacharunderscore}{\kern0pt}zwf}\ {\isasymlbrace}\isaconst{roNot}{\isasymrbrace}\ {\isasymlbrace}\isaconst{roOr}{\isasymrbrace}\ {\isasymlbrace}\isaconst{roEq}{\isasymrbrace}\ {\isadigit{1}}{\isadigit{0}}\ {\isadigit{1}}{\isadigit{1}}\ \isavar{{\isasymphi}}{\isacharsemicolon}{\kern0pt}\ \isavar{dx}\ {\isacharless}{\kern0pt}\ {\isadigit{4}}{\isacharsemicolon}{\kern0pt}\ \isavar{dy}\ {\isacharless}{\kern0pt}\ {\isadigit{4}}{\isasymrbrakk}\ {\isasymLongrightarrow}\ \isaconst{gset{\isacharunderscore}{\kern0pt}ops{\isachardot}{\kern0pt}gtg{\isacharunderscore}{\kern0pt}R}\ \isavar{sEq}\ \isavar{sMem}\ \isavar{sAll}\ {\isacharparenleft}{\kern0pt}\isaconst{Suc}\ {\isacharparenleft}{\kern0pt}\isaconst{Suc}\ {\isacharparenleft}{\kern0pt}\isaconst{Suc}\ {\isacharparenleft}{\kern0pt}\isaconst{Suc}\ \isavar{K}{\isacharparenright}{\kern0pt}{\isacharparenright}{\kern0pt}{\isacharparenright}{\kern0pt}{\isacharparenright}{\kern0pt}\ {\isacharparenleft}{\kern0pt}\isaconst{case{\isacharunderscore}{\kern0pt}nat}\ \isavar{a}\ {\isacharparenleft}{\kern0pt}\isaconst{case{\isacharunderscore}{\kern0pt}nat}\ \isavar{b}\ {\isacharparenleft}{\kern0pt}\isaconst{case{\isacharunderscore}{\kern0pt}nat}\ \isavar{c}\ {\isacharparenleft}{\kern0pt}\isaconst{case{\isacharunderscore}{\kern0pt}nat}\ \isavar{d}\ \isavar{{\isasymsigma}}{\isacharparenright}{\kern0pt}{\isacharparenright}{\kern0pt}{\isacharparenright}{\kern0pt}{\isacharparenright}{\kern0pt}\ {\isacharparenleft}{\kern0pt}\isaconst{zopen{\isadigit{2}}}\ \isavar{dx}\ \isavar{dy}\ {\isadigit{4}}\ \isavar{{\isasymphi}}{\isacharparenright}{\kern0pt}\ {\isacharequal}{\kern0pt}\ \isaconst{gset{\isacharunderscore}{\kern0pt}ops{\isachardot}{\kern0pt}gtg{\isacharunderscore}{\kern0pt}R}\ \isavar{sEq}\ \isavar{sMem}\ \isavar{sAll}\ {\isacharparenleft}{\kern0pt}\isaconst{Suc}\ {\isacharparenleft}{\kern0pt}\isaconst{Suc}\ \isavar{K}{\isacharparenright}{\kern0pt}{\isacharparenright}{\kern0pt}\ {\isacharparenleft}{\kern0pt}\isaconst{case{\isacharunderscore}{\kern0pt}nat}\ {\isacharparenleft}{\kern0pt}case\ \isavar{dx}\ of\ {\isadigit{0}}\ {\isasymRightarrow}\ \isavar{a}\ {\isacharbar}{\kern0pt}\ \isaconst{Suc}\ {\isadigit{0}}\ {\isasymRightarrow}\ \isavar{b}\ {\isacharbar}{\kern0pt}\ \isaconst{Suc}\ {\isacharparenleft}{\kern0pt}\isaconst{Suc}\ {\isadigit{0}}{\isacharparenright}{\kern0pt}\ {\isasymRightarrow}\ \isavar{c}\ {\isacharbar}{\kern0pt}\ \isaconst{Suc}\ {\isacharparenleft}{\kern0pt}\isaconst{Suc}\ {\isacharparenleft}{\kern0pt}\isaconst{Suc}\ {\isadigit{0}}{\isacharparenright}{\kern0pt}{\isacharparenright}{\kern0pt}\ {\isasymRightarrow}\ \isavar{d}\ {\isacharbar}{\kern0pt}\ \isaconst{Suc}\ {\isacharparenleft}{\kern0pt}\isaconst{Suc}\ {\isacharparenleft}{\kern0pt}\isaconst{Suc}\ {\isacharparenleft}{\kern0pt}\isaconst{Suc}\ \isabound{xa}{\isacharparenright}{\kern0pt}{\isacharparenright}{\kern0pt}{\isacharparenright}{\kern0pt}\ {\isasymRightarrow}\ \isavar{{\isasymsigma}}\ \isabound{xa}{\isacharparenright}{\kern0pt}\ {\isacharparenleft}{\kern0pt}\isaconst{case{\isacharunderscore}{\kern0pt}nat}\ {\isacharparenleft}{\kern0pt}case\ \isavar{dy}\ of\ {\isadigit{0}}\ {\isasymRightarrow}\ \isavar{a}\ {\isacharbar}{\kern0pt}\ \isaconst{Suc}\ {\isadigit{0}}\ {\isasymRightarrow}\ \isavar{b}\ {\isacharbar}{\kern0pt}\ \isaconst{Suc}\ {\isacharparenleft}{\kern0pt}\isaconst{Suc}\ {\isadigit{0}}{\isacharparenright}{\kern0pt}\ {\isasymRightarrow}\ \isavar{c}\ {\isacharbar}{\kern0pt}\ \isaconst{Suc}\ {\isacharparenleft}{\kern0pt}\isaconst{Suc}\ {\isacharparenleft}{\kern0pt}\isaconst{Suc}\ {\isadigit{0}}{\isacharparenright}{\kern0pt}{\isacharparenright}{\kern0pt}\ {\isasymRightarrow}\ \isavar{d}\ {\isacharbar}{\kern0pt}\ \isaconst{Suc}\ {\isacharparenleft}{\kern0pt}\isaconst{Suc}\ {\isacharparenleft}{\kern0pt}\isaconst{Suc}\ {\isacharparenleft}{\kern0pt}\isaconst{Suc}\ \isabound{xa}{\isacharparenright}{\kern0pt}{\isacharparenright}{\kern0pt}{\isacharparenright}{\kern0pt}\ {\isasymRightarrow}\ \isavar{{\isasymsigma}}\ \isabound{xa}{\isacharparenright}{\kern0pt}\ \isavar{{\isasymsigma}}{\isacharparenright}{\kern0pt}{\isacharparenright}{\kern0pt}\ \isavar{{\isasymphi}}}%
}%
\SNIP{Hybrids-Paper-Statements:thm:gtg-T-top+1-0}{%
\isakeywordONE{thm}\isamarkupfalse%
\ gtg{\isacharunderscore}{\kern0pt}T{\isacharunderscore}{\kern0pt}top%
\isanewline%
}%
\SNIP{Hybrids-Paper-Statements:thm:gtg-T-top+1-1}{%
\isa{{\isasymlbrakk}\isaconst{gml{\isacharunderscore}{\kern0pt}pib}\ \isavar{sS}\ \isavar{sEq}\ \isavar{sMem}\ \isavar{sAll}\ \isavar{W}\ \isavar{HS}\ \isavar{ent}\ \isavar{sEmp}\ \isavar{sPair}\ \isavar{sUni}\ \isavar{sPow}\ \isavar{sSep}\ \isavar{sRep}{\isacharsemicolon}{\kern0pt}\ \isaconst{wfcW}\ \isavar{W}\ \isavar{{\isasymGamma}}{\isacharsemicolon}{\kern0pt}\ \isavar{ent}\ \isavar{{\isasymGamma}}\ {\isacharparenleft}{\kern0pt}\isaconst{gset{\isacharunderscore}{\kern0pt}ops{\isachardot}{\kern0pt}gtg{\isacharunderscore}{\kern0pt}T}\ \isavar{sEq}\ \isavar{sMem}\ \isavar{sAll}\ {\isacharparenleft}{\kern0pt}\isaconst{Suc}\ \isavar{k}{\isacharparenright}{\kern0pt}{\isacharparenright}{\kern0pt}{\isacharsemicolon}{\kern0pt}\ {\isasymAnd}\isabound{{\isasymDelta}}\ \isabound{V}{\isachardot}{\kern0pt}\ {\isasymlbrakk}\isaconst{wfcW}\ \isavar{W}\ \isabound{{\isasymDelta}}{\isacharsemicolon}{\kern0pt}\ {\isasymAnd}\isabound{{\isasymphi}}{\isachardot}{\kern0pt}\ \isavar{ent}\ \isavar{{\isasymGamma}}\ \isabound{{\isasymphi}}\ {\isasymLongrightarrow}\ \isavar{ent}\ \isabound{{\isasymDelta}}\ \isabound{{\isasymphi}}{\isacharsemicolon}{\kern0pt}\ \isavar{ent}\ \isabound{{\isasymDelta}}\ {\isacharparenleft}{\kern0pt}\isavar{sS}\ \isabound{V}{\isacharparenright}{\kern0pt}{\isacharsemicolon}{\kern0pt}\ \isavar{ent}\ \isabound{{\isasymDelta}}\ {\isacharparenleft}{\kern0pt}\isaconst{gset{\isacharunderscore}{\kern0pt}ops{\isachardot}{\kern0pt}gml{\isacharunderscore}{\kern0pt}Univ{\isadigit{0}}}\ \isavar{sEq}\ \isavar{sMem}\ \isavar{sAll}\ \isabound{V}{\isacharparenright}{\kern0pt}{\isacharsemicolon}{\kern0pt}\ \isavar{ent}\ \isabound{{\isasymDelta}}\ {\isacharparenleft}{\kern0pt}\isaconst{gset{\isacharunderscore}{\kern0pt}ops{\isachardot}{\kern0pt}gtg{\isacharunderscore}{\kern0pt}R}\ \isavar{sEq}\ \isavar{sMem}\ \isavar{sAll}\ {\isadigit{0}}\ {\isacharparenleft}{\kern0pt}{\isasymlambda}{\isacharunderscore}{\kern0pt}{\isachardot}{\kern0pt}\ \isabound{V}{\isacharparenright}{\kern0pt}\ {\isacharparenleft}{\kern0pt}\isaconst{gtg{\isacharunderscore}{\kern0pt}cT}\ \isavar{k}{\isacharparenright}{\kern0pt}{\isacharparenright}{\kern0pt}{\isasymrbrakk}\ {\isasymLongrightarrow}\ \isavar{ent}\ \isabound{{\isasymDelta}}\ \isavar{G}{\isasymrbrakk}\ {\isasymLongrightarrow}\ \isavar{ent}\ \isavar{{\isasymGamma}}\ \isavar{G}}%
}%
\SNIP{Hybrids-Paper-Statements:thm:gtg-chain-mem+1-0}{%
\isakeywordONE{thm}\isamarkupfalse%
\ gtg{\isacharunderscore}{\kern0pt}chain{\isacharunderscore}{\kern0pt}mem%
\isanewline%
}%
\SNIP{Hybrids-Paper-Statements:thm:gtg-chain-mem+1-1}{%
\isa{{\isasymlbrakk}\isaconst{gml{\isacharunderscore}{\kern0pt}pib}\ \isavar{sS}\ \isavar{sEq}\ \isavar{sMem}\ \isavar{sAll}\ \isavar{W}\ \isavar{HS}\ \isavar{ent}\ \isavar{sEmp}\ \isavar{sPair}\ \isavar{sUni}\ \isavar{sPow}\ \isavar{sSep}\ \isavar{sRep}{\isacharsemicolon}{\kern0pt}\ {\isasymforall}\isabound{i}{\isasymle}\isavar{k}{\isachardot}{\kern0pt}\ \isavar{ent}\ \isavar{{\isasymDelta}}\ {\isacharparenleft}{\kern0pt}\isavar{sS}\ {\isacharparenleft}{\kern0pt}\isavar{U}\ \isabound{i}{\isacharparenright}{\kern0pt}{\isacharparenright}{\kern0pt}{\isacharsemicolon}{\kern0pt}\ {\isasymforall}\isabound{i}{\isasymle}\isavar{k}{\isachardot}{\kern0pt}\ \isavar{ent}\ \isavar{{\isasymDelta}}\ {\isacharparenleft}{\kern0pt}\isaconst{gset{\isacharunderscore}{\kern0pt}ops{\isachardot}{\kern0pt}gml{\isacharunderscore}{\kern0pt}Univ{\isadigit{0}}}\ \isavar{sEq}\ \isavar{sMem}\ \isavar{sAll}\ {\isacharparenleft}{\kern0pt}\isavar{U}\ \isabound{i}{\isacharparenright}{\kern0pt}{\isacharparenright}{\kern0pt}{\isacharsemicolon}{\kern0pt}\ {\isasymforall}\isabound{i}{\isacharless}{\kern0pt}\isavar{k}{\isachardot}{\kern0pt}\ \isavar{ent}\ \isavar{{\isasymDelta}}\ {\isacharparenleft}{\kern0pt}\isavar{sMem}\ {\isacharparenleft}{\kern0pt}\isavar{U}\ \isabound{i}{\isacharparenright}{\kern0pt}\ {\isacharparenleft}{\kern0pt}\isavar{U}\ {\isacharparenleft}{\kern0pt}\isaconst{Suc}\ \isabound{i}{\isacharparenright}{\kern0pt}{\isacharparenright}{\kern0pt}{\isacharparenright}{\kern0pt}{\isacharsemicolon}{\kern0pt}\ \isavar{i}\ {\isacharless}{\kern0pt}\ \isavar{j}{\isacharsemicolon}{\kern0pt}\ \isavar{j}\ {\isasymle}\ \isavar{k}{\isasymrbrakk}\ {\isasymLongrightarrow}\ \isavar{ent}\ \isavar{{\isasymDelta}}\ {\isacharparenleft}{\kern0pt}\isavar{sMem}\ {\isacharparenleft}{\kern0pt}\isavar{U}\ \isavar{i}{\isacharparenright}{\kern0pt}\ {\isacharparenleft}{\kern0pt}\isavar{U}\ \isavar{j}{\isacharparenright}{\kern0pt}{\isacharparenright}{\kern0pt}}%
}%
\SNIP{Hybrids-Paper-Statements:thm:gtg-inf-of-Univ0+1-0}{%
\isakeywordONE{thm}\isamarkupfalse%
\ gtg{\isacharunderscore}{\kern0pt}inf{\isacharunderscore}{\kern0pt}of{\isacharunderscore}{\kern0pt}Univ{\isadigit{0}}%
\isanewline%
}%
\SNIP{Hybrids-Paper-Statements:thm:gtg-inf-of-Univ0+1-1}{%
\isa{{\isasymlbrakk}\isaconst{gml{\isacharunderscore}{\kern0pt}pib}\ \isavar{sS}\ \isavar{sEq}\ \isavar{sMem}\ \isavar{sAll}\ \isavar{W}\ \isavar{HS}\ \isavar{ent}\ \isavar{sEmp}\ \isavar{sPair}\ \isavar{sUni}\ \isavar{sPow}\ \isavar{sSep}\ \isavar{sRep}{\isacharsemicolon}{\kern0pt}\ \isaconst{wfcW}\ \isavar{W}\ \isavar{{\isasymDelta}}{\isacharsemicolon}{\kern0pt}\ \isavar{ent}\ \isavar{{\isasymDelta}}\ {\isacharparenleft}{\kern0pt}\isavar{sS}\ \isavar{u}{\isacharparenright}{\kern0pt}{\isacharsemicolon}{\kern0pt}\ \isavar{ent}\ \isavar{{\isasymDelta}}\ {\isacharparenleft}{\kern0pt}\isaconst{gset{\isacharunderscore}{\kern0pt}ops{\isachardot}{\kern0pt}gml{\isacharunderscore}{\kern0pt}Univ{\isadigit{0}}}\ \isavar{sEq}\ \isavar{sMem}\ \isavar{sAll}\ \isavar{u}{\isacharparenright}{\kern0pt}{\isasymrbrakk}\ {\isasymLongrightarrow}\ \isavar{ent}\ \isavar{{\isasymDelta}}\ {\isacharparenleft}{\kern0pt}\isaconst{gset{\isacharunderscore}{\kern0pt}ops{\isachardot}{\kern0pt}gz{\isacharunderscore}{\kern0pt}tr}\ \isavar{sEq}\ \isavar{sMem}\ \isavar{sAll}\ {\isacharparenleft}{\kern0pt}\isaconst{zf{\isacharunderscore}{\kern0pt}syntax{\isachardot}{\kern0pt}zf{\isacharunderscore}{\kern0pt}inf}\ {\isasymlbrace}\isaconst{roNot}{\isasymrbrace}\ {\isasymlbrace}\isaconst{roOr}{\isasymrbrace}\ {\isasymlbrace}\isaconst{roEq}{\isasymrbrace}\ {\isadigit{1}}{\isadigit{0}}\ {\isadigit{1}}{\isadigit{1}}{\isacharparenright}{\kern0pt}{\isacharparenright}{\kern0pt}}%
}%
\SNIP{Hybrids-Paper-Statements:thm:gtg-pure-A+1-0}{%
\isakeywordONE{thm}\isamarkupfalse%
\ gtg{\isacharunderscore}{\kern0pt}pure{\isacharunderscore}{\kern0pt}A%
\isanewline%
}%
\SNIP{Hybrids-Paper-Statements:thm:gtg-pure-A+1-1}{%
\isa{\isaconst{gml{\isacharunderscore}{\kern0pt}pib}\ \isavar{sS}\ \isavar{sEq}\ \isavar{sMem}\ \isavar{sAll}\ \isavar{W}\ \isavar{HS}\ \isavar{ent}\ \isavar{sEmp}\ \isavar{sPair}\ \isavar{sUni}\ \isavar{sPow}\ \isavar{sSep}\ \isavar{sRep}\ {\isasymLongrightarrow}\ \isaconst{gset{\isacharunderscore}{\kern0pt}ops{\isachardot}{\kern0pt}pure{\isacharunderscore}{\kern0pt}fm}\ \isavar{sEq}\ \isavar{sMem}\ \isavar{sAll}\ {\isadigit{0}}\ {\isacharparenleft}{\kern0pt}\isaconst{gset{\isacharunderscore}{\kern0pt}ops{\isachardot}{\kern0pt}gtg{\isacharunderscore}{\kern0pt}A}\ \isavar{sEq}\ \isavar{sMem}\ \isavar{sAll}{\isacharparenright}{\kern0pt}}%
}%
\SNIP{Hybrids-Paper-Statements:thm:gtg-pure-T+1-0}{%
\isakeywordONE{thm}\isamarkupfalse%
\ gtg{\isacharunderscore}{\kern0pt}pure{\isacharunderscore}{\kern0pt}T%
\isanewline%
}%
\SNIP{Hybrids-Paper-Statements:thm:gtg-pure-T+1-1}{%
\isa{\isaconst{gml{\isacharunderscore}{\kern0pt}pib}\ \isavar{sS}\ \isavar{sEq}\ \isavar{sMem}\ \isavar{sAll}\ \isavar{W}\ \isavar{HS}\ \isavar{ent}\ \isavar{sEmp}\ \isavar{sPair}\ \isavar{sUni}\ \isavar{sPow}\ \isavar{sSep}\ \isavar{sRep}\ {\isasymLongrightarrow}\ \isaconst{gset{\isacharunderscore}{\kern0pt}ops{\isachardot}{\kern0pt}pure{\isacharunderscore}{\kern0pt}fm}\ \isavar{sEq}\ \isavar{sMem}\ \isavar{sAll}\ {\isadigit{0}}\ {\isacharparenleft}{\kern0pt}\isaconst{gset{\isacharunderscore}{\kern0pt}ops{\isachardot}{\kern0pt}gtg{\isacharunderscore}{\kern0pt}T}\ \isavar{sEq}\ \isavar{sMem}\ \isavar{sAll}\ \isavar{k}{\isacharparenright}{\kern0pt}}%
}%
\SNIP{Hybrids-Paper-Statements:thm:gtg-rel-ext+1-0}{%
\isakeywordONE{thm}\isamarkupfalse%
\ gtg{\isacharunderscore}{\kern0pt}rel{\isacharunderscore}{\kern0pt}ext%
\isanewline%
}%
\SNIP{Hybrids-Paper-Statements:thm:gtg-rel-ext+1-1}{%
\isa{{\isasymlbrakk}\isaconst{gml{\isacharunderscore}{\kern0pt}pib}\ \isavar{sS}\ \isavar{sEq}\ \isavar{sMem}\ \isavar{sAll}\ \isavar{W}\ \isavar{HS}\ \isavar{ent}\ \isavar{sEmp}\ \isavar{sPair}\ \isavar{sUni}\ \isavar{sPow}\ \isavar{sSep}\ \isavar{sRep}{\isacharsemicolon}{\kern0pt}\ \isaconst{wfcW}\ \isavar{W}\ \isavar{{\isasymDelta}}{\isacharsemicolon}{\kern0pt}\ {\isasymAnd}\isabound{i}{\isachardot}{\kern0pt}\ \isavar{ent}\ \isavar{{\isasymDelta}}\ {\isacharparenleft}{\kern0pt}\isavar{sS}\ {\isacharparenleft}{\kern0pt}\isavar{{\isasymsigma}}\ \isabound{i}{\isacharparenright}{\kern0pt}{\isacharparenright}{\kern0pt}{\isacharsemicolon}{\kern0pt}\ \isavar{{\isasymsigma}}\ \isavar{K}\ {\isacharequal}{\kern0pt}\ \isavar{U}{\isacharsemicolon}{\kern0pt}\ \isavar{ent}\ \isavar{{\isasymDelta}}\ {\isacharparenleft}{\kern0pt}\isaconst{gset{\isacharunderscore}{\kern0pt}ops{\isachardot}{\kern0pt}gml{\isacharunderscore}{\kern0pt}Univ{\isadigit{0}}}\ \isavar{sEq}\ \isavar{sMem}\ \isavar{sAll}\ \isavar{U}{\isacharparenright}{\kern0pt}{\isasymrbrakk}\ {\isasymLongrightarrow}\ \isavar{ent}\ \isavar{{\isasymDelta}}\ {\isacharparenleft}{\kern0pt}\isaconst{gset{\isacharunderscore}{\kern0pt}ops{\isachardot}{\kern0pt}gtg{\isacharunderscore}{\kern0pt}R}\ \isavar{sEq}\ \isavar{sMem}\ \isavar{sAll}\ \isavar{K}\ \isavar{{\isasymsigma}}\ {\isacharparenleft}{\kern0pt}\isaconst{zf{\isacharunderscore}{\kern0pt}syntax{\isachardot}{\kern0pt}zf{\isacharunderscore}{\kern0pt}ext}\ {\isasymlbrace}\isaconst{roNot}{\isasymrbrace}\ {\isasymlbrace}\isaconst{roOr}{\isasymrbrace}\ {\isasymlbrace}\isaconst{roEq}{\isasymrbrace}\ {\isadigit{1}}{\isadigit{0}}\ {\isadigit{1}}{\isadigit{1}}{\isacharparenright}{\kern0pt}{\isacharparenright}{\kern0pt}}%
}%
\SNIP{Hybrids-Paper-Statements:thm:gtg-rel-inf+1-0}{%
\isakeywordONE{thm}\isamarkupfalse%
\ gtg{\isacharunderscore}{\kern0pt}rel{\isacharunderscore}{\kern0pt}inf%
\isanewline%
}%
\SNIP{Hybrids-Paper-Statements:thm:gtg-rel-inf+1-1}{%
\isa{{\isasymlbrakk}\isaconst{gml{\isacharunderscore}{\kern0pt}pib}\ \isavar{sS}\ \isavar{sEq}\ \isavar{sMem}\ \isavar{sAll}\ \isavar{W}\ \isavar{HS}\ \isavar{ent}\ \isavar{sEmp}\ \isavar{sPair}\ \isavar{sUni}\ \isavar{sPow}\ \isavar{sSep}\ \isavar{sRep}{\isacharsemicolon}{\kern0pt}\ \isaconst{wfcW}\ \isavar{W}\ \isavar{{\isasymDelta}}{\isacharsemicolon}{\kern0pt}\ {\isasymAnd}\isabound{i}{\isachardot}{\kern0pt}\ \isavar{ent}\ \isavar{{\isasymDelta}}\ {\isacharparenleft}{\kern0pt}\isavar{sS}\ {\isacharparenleft}{\kern0pt}\isavar{{\isasymsigma}}\ \isabound{i}{\isacharparenright}{\kern0pt}{\isacharparenright}{\kern0pt}{\isacharsemicolon}{\kern0pt}\ \isavar{{\isasymsigma}}\ \isavar{K}\ {\isacharequal}{\kern0pt}\ \isavar{U}{\isacharsemicolon}{\kern0pt}\ \isavar{ent}\ \isavar{{\isasymDelta}}\ {\isacharparenleft}{\kern0pt}\isaconst{gset{\isacharunderscore}{\kern0pt}ops{\isachardot}{\kern0pt}gml{\isacharunderscore}{\kern0pt}Univ{\isadigit{0}}}\ \isavar{sEq}\ \isavar{sMem}\ \isavar{sAll}\ \isavar{U}{\isacharparenright}{\kern0pt}{\isasymrbrakk}\ {\isasymLongrightarrow}\ \isavar{ent}\ \isavar{{\isasymDelta}}\ {\isacharparenleft}{\kern0pt}\isaconst{gset{\isacharunderscore}{\kern0pt}ops{\isachardot}{\kern0pt}gtg{\isacharunderscore}{\kern0pt}R}\ \isavar{sEq}\ \isavar{sMem}\ \isavar{sAll}\ \isavar{K}\ \isavar{{\isasymsigma}}\ {\isacharparenleft}{\kern0pt}\isaconst{zf{\isacharunderscore}{\kern0pt}syntax{\isachardot}{\kern0pt}zf{\isacharunderscore}{\kern0pt}inf}\ {\isasymlbrace}\isaconst{roNot}{\isasymrbrace}\ {\isasymlbrace}\isaconst{roOr}{\isasymrbrace}\ {\isasymlbrace}\isaconst{roEq}{\isasymrbrace}\ {\isadigit{1}}{\isadigit{0}}\ {\isadigit{1}}{\isadigit{1}}{\isacharparenright}{\kern0pt}{\isacharparenright}{\kern0pt}}%
}%
\SNIP{Hybrids-Paper-Statements:thm:gtg-rel-pair+1-0}{%
\isakeywordONE{thm}\isamarkupfalse%
\ gtg{\isacharunderscore}{\kern0pt}rel{\isacharunderscore}{\kern0pt}pair%
\isanewline%
}%
\SNIP{Hybrids-Paper-Statements:thm:gtg-rel-pair+1-1}{%
\isa{{\isasymlbrakk}\isaconst{gml{\isacharunderscore}{\kern0pt}pib}\ \isavar{sS}\ \isavar{sEq}\ \isavar{sMem}\ \isavar{sAll}\ \isavar{W}\ \isavar{HS}\ \isavar{ent}\ \isavar{sEmp}\ \isavar{sPair}\ \isavar{sUni}\ \isavar{sPow}\ \isavar{sSep}\ \isavar{sRep}{\isacharsemicolon}{\kern0pt}\ \isaconst{wfcW}\ \isavar{W}\ \isavar{{\isasymDelta}}{\isacharsemicolon}{\kern0pt}\ {\isasymAnd}\isabound{i}{\isachardot}{\kern0pt}\ \isavar{ent}\ \isavar{{\isasymDelta}}\ {\isacharparenleft}{\kern0pt}\isavar{sS}\ {\isacharparenleft}{\kern0pt}\isavar{{\isasymsigma}}\ \isabound{i}{\isacharparenright}{\kern0pt}{\isacharparenright}{\kern0pt}{\isacharsemicolon}{\kern0pt}\ \isavar{{\isasymsigma}}\ \isavar{K}\ {\isacharequal}{\kern0pt}\ \isavar{U}{\isacharsemicolon}{\kern0pt}\ \isavar{ent}\ \isavar{{\isasymDelta}}\ {\isacharparenleft}{\kern0pt}\isaconst{gset{\isacharunderscore}{\kern0pt}ops{\isachardot}{\kern0pt}gml{\isacharunderscore}{\kern0pt}Univ{\isadigit{0}}}\ \isavar{sEq}\ \isavar{sMem}\ \isavar{sAll}\ \isavar{U}{\isacharparenright}{\kern0pt}{\isasymrbrakk}\ {\isasymLongrightarrow}\ \isavar{ent}\ \isavar{{\isasymDelta}}\ {\isacharparenleft}{\kern0pt}\isaconst{gset{\isacharunderscore}{\kern0pt}ops{\isachardot}{\kern0pt}gtg{\isacharunderscore}{\kern0pt}R}\ \isavar{sEq}\ \isavar{sMem}\ \isavar{sAll}\ \isavar{K}\ \isavar{{\isasymsigma}}\ {\isacharparenleft}{\kern0pt}\isaconst{zf{\isacharunderscore}{\kern0pt}syntax{\isachardot}{\kern0pt}zf{\isacharunderscore}{\kern0pt}pair}\ {\isasymlbrace}\isaconst{roNot}{\isasymrbrace}\ {\isasymlbrace}\isaconst{roOr}{\isasymrbrace}\ {\isasymlbrace}\isaconst{roEq}{\isasymrbrace}\ {\isadigit{1}}{\isadigit{0}}\ {\isadigit{1}}{\isadigit{1}}{\isacharparenright}{\kern0pt}{\isacharparenright}{\kern0pt}}%
}%
\SNIP{Hybrids-Paper-Statements:thm:gtg-rel-pow+1-0}{%
\isakeywordONE{thm}\isamarkupfalse%
\ gtg{\isacharunderscore}{\kern0pt}rel{\isacharunderscore}{\kern0pt}pow%
\isanewline%
}%
\SNIP{Hybrids-Paper-Statements:thm:gtg-rel-pow+1-1}{%
\isa{{\isasymlbrakk}\isaconst{gml{\isacharunderscore}{\kern0pt}pib}\ \isavar{sS}\ \isavar{sEq}\ \isavar{sMem}\ \isavar{sAll}\ \isavar{W}\ \isavar{HS}\ \isavar{ent}\ \isavar{sEmp}\ \isavar{sPair}\ \isavar{sUni}\ \isavar{sPow}\ \isavar{sSep}\ \isavar{sRep}{\isacharsemicolon}{\kern0pt}\ \isaconst{wfcW}\ \isavar{W}\ \isavar{{\isasymDelta}}{\isacharsemicolon}{\kern0pt}\ {\isasymAnd}\isabound{i}{\isachardot}{\kern0pt}\ \isavar{ent}\ \isavar{{\isasymDelta}}\ {\isacharparenleft}{\kern0pt}\isavar{sS}\ {\isacharparenleft}{\kern0pt}\isavar{{\isasymsigma}}\ \isabound{i}{\isacharparenright}{\kern0pt}{\isacharparenright}{\kern0pt}{\isacharsemicolon}{\kern0pt}\ \isavar{{\isasymsigma}}\ \isavar{K}\ {\isacharequal}{\kern0pt}\ \isavar{U}{\isacharsemicolon}{\kern0pt}\ \isavar{ent}\ \isavar{{\isasymDelta}}\ {\isacharparenleft}{\kern0pt}\isaconst{gset{\isacharunderscore}{\kern0pt}ops{\isachardot}{\kern0pt}gml{\isacharunderscore}{\kern0pt}Univ{\isadigit{0}}}\ \isavar{sEq}\ \isavar{sMem}\ \isavar{sAll}\ \isavar{U}{\isacharparenright}{\kern0pt}{\isasymrbrakk}\ {\isasymLongrightarrow}\ \isavar{ent}\ \isavar{{\isasymDelta}}\ {\isacharparenleft}{\kern0pt}\isaconst{gset{\isacharunderscore}{\kern0pt}ops{\isachardot}{\kern0pt}gtg{\isacharunderscore}{\kern0pt}R}\ \isavar{sEq}\ \isavar{sMem}\ \isavar{sAll}\ \isavar{K}\ \isavar{{\isasymsigma}}\ {\isacharparenleft}{\kern0pt}\isaconst{zf{\isacharunderscore}{\kern0pt}syntax{\isachardot}{\kern0pt}zf{\isacharunderscore}{\kern0pt}pow}\ {\isasymlbrace}\isaconst{roNot}{\isasymrbrace}\ {\isasymlbrace}\isaconst{roOr}{\isasymrbrace}\ {\isadigit{1}}{\isadigit{0}}\ {\isadigit{1}}{\isadigit{1}}{\isacharparenright}{\kern0pt}{\isacharparenright}{\kern0pt}}%
}%
\SNIP{Hybrids-Paper-Statements:thm:gtg-rel-sep+1-0}{%
\isakeywordONE{thm}\isamarkupfalse%
\ gtg{\isacharunderscore}{\kern0pt}rel{\isacharunderscore}{\kern0pt}sep%
\isanewline%
}%
\SNIP{Hybrids-Paper-Statements:thm:gtg-rel-sep+1-1}{%
\isa{{\isasymlbrakk}\isaconst{gml{\isacharunderscore}{\kern0pt}pib}\ \isavar{sS}\ \isavar{sEq}\ \isavar{sMem}\ \isavar{sAll}\ \isavar{W}\ \isavar{HS}\ \isavar{ent}\ \isavar{sEmp}\ \isavar{sPair}\ \isavar{sUni}\ \isavar{sPow}\ \isavar{sSep}\ \isavar{sRep}{\isacharsemicolon}{\kern0pt}\ \isaconst{zf{\isacharunderscore}{\kern0pt}syntax{\isachardot}{\kern0pt}zz{\isacharunderscore}{\kern0pt}zwf}\ {\isasymlbrace}\isaconst{roNot}{\isasymrbrace}\ {\isasymlbrace}\isaconst{roOr}{\isasymrbrace}\ {\isasymlbrace}\isaconst{roEq}{\isasymrbrace}\ {\isadigit{1}}{\isadigit{0}}\ {\isadigit{1}}{\isadigit{1}}\ \isavar{{\isasymphi}}{\isacharsemicolon}{\kern0pt}\ \isaconst{wfcW}\ \isavar{W}\ \isavar{{\isasymDelta}}{\isacharsemicolon}{\kern0pt}\ {\isasymAnd}\isabound{i}{\isachardot}{\kern0pt}\ \isavar{ent}\ \isavar{{\isasymDelta}}\ {\isacharparenleft}{\kern0pt}\isavar{sS}\ {\isacharparenleft}{\kern0pt}\isavar{{\isasymsigma}}\ \isabound{i}{\isacharparenright}{\kern0pt}{\isacharparenright}{\kern0pt}{\isacharsemicolon}{\kern0pt}\ \isavar{{\isasymsigma}}\ \isavar{K}\ {\isacharequal}{\kern0pt}\ \isavar{U}{\isacharsemicolon}{\kern0pt}\ \isavar{ent}\ \isavar{{\isasymDelta}}\ {\isacharparenleft}{\kern0pt}\isaconst{gset{\isacharunderscore}{\kern0pt}ops{\isachardot}{\kern0pt}gml{\isacharunderscore}{\kern0pt}Univ{\isadigit{0}}}\ \isavar{sEq}\ \isavar{sMem}\ \isavar{sAll}\ \isavar{U}{\isacharparenright}{\kern0pt}{\isasymrbrakk}\ {\isasymLongrightarrow}\ \isavar{ent}\ \isavar{{\isasymDelta}}\ {\isacharparenleft}{\kern0pt}\isaconst{gset{\isacharunderscore}{\kern0pt}ops{\isachardot}{\kern0pt}gtg{\isacharunderscore}{\kern0pt}R}\ \isavar{sEq}\ \isavar{sMem}\ \isavar{sAll}\ \isavar{K}\ \isavar{{\isasymsigma}}\ {\isacharparenleft}{\kern0pt}\isaconst{zf{\isacharunderscore}{\kern0pt}syntax{\isachardot}{\kern0pt}zf{\isacharunderscore}{\kern0pt}sep}\ {\isasymlbrace}\isaconst{roNot}{\isasymrbrace}\ {\isasymlbrace}\isaconst{roOr}{\isasymrbrace}\ {\isadigit{1}}{\isadigit{0}}\ {\isadigit{1}}{\isadigit{1}}\ \isavar{{\isasymphi}}{\isacharparenright}{\kern0pt}{\isacharparenright}{\kern0pt}}%
}%
\SNIP{Hybrids-Paper-Statements:thm:gtg-rel-union+1-0}{%
\isakeywordONE{thm}\isamarkupfalse%
\ gtg{\isacharunderscore}{\kern0pt}rel{\isacharunderscore}{\kern0pt}union%
\isanewline%
}%
\SNIP{Hybrids-Paper-Statements:thm:gtg-rel-union+1-1}{%
\isa{{\isasymlbrakk}\isaconst{gml{\isacharunderscore}{\kern0pt}pib}\ \isavar{sS}\ \isavar{sEq}\ \isavar{sMem}\ \isavar{sAll}\ \isavar{W}\ \isavar{HS}\ \isavar{ent}\ \isavar{sEmp}\ \isavar{sPair}\ \isavar{sUni}\ \isavar{sPow}\ \isavar{sSep}\ \isavar{sRep}{\isacharsemicolon}{\kern0pt}\ \isaconst{wfcW}\ \isavar{W}\ \isavar{{\isasymDelta}}{\isacharsemicolon}{\kern0pt}\ {\isasymAnd}\isabound{i}{\isachardot}{\kern0pt}\ \isavar{ent}\ \isavar{{\isasymDelta}}\ {\isacharparenleft}{\kern0pt}\isavar{sS}\ {\isacharparenleft}{\kern0pt}\isavar{{\isasymsigma}}\ \isabound{i}{\isacharparenright}{\kern0pt}{\isacharparenright}{\kern0pt}{\isacharsemicolon}{\kern0pt}\ \isavar{{\isasymsigma}}\ \isavar{K}\ {\isacharequal}{\kern0pt}\ \isavar{U}{\isacharsemicolon}{\kern0pt}\ \isavar{ent}\ \isavar{{\isasymDelta}}\ {\isacharparenleft}{\kern0pt}\isaconst{gset{\isacharunderscore}{\kern0pt}ops{\isachardot}{\kern0pt}gml{\isacharunderscore}{\kern0pt}Univ{\isadigit{0}}}\ \isavar{sEq}\ \isavar{sMem}\ \isavar{sAll}\ \isavar{U}{\isacharparenright}{\kern0pt}{\isasymrbrakk}\ {\isasymLongrightarrow}\ \isavar{ent}\ \isavar{{\isasymDelta}}\ {\isacharparenleft}{\kern0pt}\isaconst{gset{\isacharunderscore}{\kern0pt}ops{\isachardot}{\kern0pt}gtg{\isacharunderscore}{\kern0pt}R}\ \isavar{sEq}\ \isavar{sMem}\ \isavar{sAll}\ \isavar{K}\ \isavar{{\isasymsigma}}\ {\isacharparenleft}{\kern0pt}\isaconst{zf{\isacharunderscore}{\kern0pt}syntax{\isachardot}{\kern0pt}zf{\isacharunderscore}{\kern0pt}union}\ {\isasymlbrace}\isaconst{roNot}{\isasymrbrace}\ {\isasymlbrace}\isaconst{roOr}{\isasymrbrace}\ {\isadigit{1}}{\isadigit{0}}\ {\isadigit{1}}{\isadigit{1}}{\isacharparenright}{\kern0pt}{\isacharparenright}{\kern0pt}}%
}%
\SNIP{Hybrids-Paper-Statements:thm:gtg-zd0-abs+1-0}{%
\isakeywordONE{thm}\isamarkupfalse%
\ gtg{\isacharunderscore}{\kern0pt}zd{\isadigit{0}}{\isacharunderscore}{\kern0pt}abs%
\isanewline%
}%
\SNIP{Hybrids-Paper-Statements:thm:gtg-zd0-abs+1-1}{%
\isa{{\isasymlbrakk}\isaconst{gml{\isacharunderscore}{\kern0pt}pib}\ \isavar{sS}\ \isavar{sEq}\ \isavar{sMem}\ \isavar{sAll}\ \isavar{W}\ \isavar{HS}\ \isavar{ent}\ \isavar{sEmp}\ \isavar{sPair}\ \isavar{sUni}\ \isavar{sPow}\ \isavar{sSep}\ \isavar{sRep}{\isacharsemicolon}{\kern0pt}\ \isaconst{gtg{\isacharunderscore}{\kern0pt}zd{\isadigit{0}}}\ \isavar{{\isasymphi}}{\isacharsemicolon}{\kern0pt}\ \isaconst{wfcW}\ \isavar{W}\ \isavar{{\isasymDelta}}{\isacharsemicolon}{\kern0pt}\ \isavar{ent}\ \isavar{{\isasymDelta}}\ {\isacharparenleft}{\kern0pt}\isavar{sS}\ {\isacharparenleft}{\kern0pt}\isavar{{\isasymsigma}}\ \isavar{k}{\isacharparenright}{\kern0pt}{\isacharparenright}{\kern0pt}{\isacharsemicolon}{\kern0pt}\ \isavar{ent}\ \isavar{{\isasymDelta}}\ {\isacharparenleft}{\kern0pt}\isaconst{gset{\isacharunderscore}{\kern0pt}ops{\isachardot}{\kern0pt}gml{\isacharunderscore}{\kern0pt}uTr}\ \isavar{sMem}\ \isavar{sAll}\ {\isacharparenleft}{\kern0pt}\isavar{{\isasymsigma}}\ \isavar{k}{\isacharparenright}{\kern0pt}{\isacharparenright}{\kern0pt}{\isacharsemicolon}{\kern0pt}\ {\isasymAnd}\isabound{i}{\isachardot}{\kern0pt}\ \isaconst{free}\ \isabound{i}\ \isavar{{\isasymphi}}\ {\isasymLongrightarrow}\ \isavar{ent}\ \isavar{{\isasymDelta}}\ {\isacharparenleft}{\kern0pt}\isavar{sMem}\ {\isacharparenleft}{\kern0pt}\isavar{{\isasymsigma}}\ \isabound{i}{\isacharparenright}{\kern0pt}\ {\isacharparenleft}{\kern0pt}\isavar{{\isasymsigma}}\ \isavar{k}{\isacharparenright}{\kern0pt}{\isacharparenright}{\kern0pt}{\isasymrbrakk}\ {\isasymLongrightarrow}\ \isavar{ent}\ \isavar{{\isasymDelta}}\ {\isacharparenleft}{\kern0pt}\isavar{{\isasymsigma}}\ {\isasymdownharpoonleft}\ \isaconst{gset{\isacharunderscore}{\kern0pt}ops{\isachardot}{\kern0pt}gz{\isacharunderscore}{\kern0pt}tr}\ \isavar{sEq}\ \isavar{sMem}\ \isavar{sAll}\ \isavar{{\isasymphi}}{\isacharparenright}{\kern0pt}\ {\isacharequal}{\kern0pt}\ \isavar{ent}\ \isavar{{\isasymDelta}}\ {\isacharparenleft}{\kern0pt}\isavar{{\isasymsigma}}\ {\isasymdownharpoonleft}\ \isaconst{gset{\isacharunderscore}{\kern0pt}ops{\isachardot}{\kern0pt}gz{\isacharunderscore}{\kern0pt}tr}\ \isavar{sEq}\ \isavar{sMem}\ \isavar{sAll}\ {\isacharparenleft}{\kern0pt}\isaconst{gtg{\isacharunderscore}{\kern0pt}rz}\ \isavar{k}\ \isavar{{\isasymphi}}{\isacharparenright}{\kern0pt}{\isacharparenright}{\kern0pt}}%
}%
\SNIP{Hybrids-Paper-Statements:thm:gtg-zd0-dec+1-0}{%
\isakeywordONE{thm}\isamarkupfalse%
\ gtg{\isacharunderscore}{\kern0pt}zd{\isadigit{0}}{\isacharunderscore}{\kern0pt}dec%
\isanewline%
}%
\SNIP{Hybrids-Paper-Statements:thm:gtg-zd0-dec+1-1}{%
\isa{{\isasymlbrakk}\isaconst{gml{\isacharunderscore}{\kern0pt}pib}\ \isavar{sS}\ \isavar{sEq}\ \isavar{sMem}\ \isavar{sAll}\ \isavar{W}\ \isavar{HS}\ \isavar{ent}\ \isavar{sEmp}\ \isavar{sPair}\ \isavar{sUni}\ \isavar{sPow}\ \isavar{sSep}\ \isavar{sRep}{\isacharsemicolon}{\kern0pt}\ \isaconst{gtg{\isacharunderscore}{\kern0pt}zd{\isadigit{0}}}\ \isavar{{\isasymphi}}{\isacharsemicolon}{\kern0pt}\ \isaconst{wfcW}\ \isavar{W}\ \isavar{{\isasymDelta}}{\isacharsemicolon}{\kern0pt}\ {\isasymAnd}\isabound{i}{\isachardot}{\kern0pt}\ \isaconst{free}\ \isabound{i}\ \isavar{{\isasymphi}}\ {\isasymLongrightarrow}\ \isavar{ent}\ \isavar{{\isasymDelta}}\ {\isacharparenleft}{\kern0pt}\isavar{sS}\ {\isacharparenleft}{\kern0pt}\isavar{{\isasymsigma}}\ \isabound{i}{\isacharparenright}{\kern0pt}{\isacharparenright}{\kern0pt}{\isasymrbrakk}\ {\isasymLongrightarrow}\ \isavar{ent}\ \isavar{{\isasymDelta}}\ {\isacharparenleft}{\kern0pt}\isavar{{\isasymsigma}}\ {\isasymdownharpoonleft}\ \isaconst{gset{\isacharunderscore}{\kern0pt}ops{\isachardot}{\kern0pt}gz{\isacharunderscore}{\kern0pt}tr}\ \isavar{sEq}\ \isavar{sMem}\ \isavar{sAll}\ \isavar{{\isasymphi}}\ \isactrlbold B{\isacharparenright}{\kern0pt}}%
}%
\SNIP{Hybrids-Paper-Statements:context:gml-api+1-0}{%
\isakeywordONE{context}\isamarkupfalse%
\ gml{\isacharunderscore}{\kern0pt}api%
}%
\SNIP{Hybrids-Paper-Statements:thm:gml-a-app-cong+1-0}{%
\isakeywordONE{thm}\isamarkupfalse%
\ gml{\isacharunderscore}{\kern0pt}a{\isacharunderscore}{\kern0pt}app{\isacharunderscore}{\kern0pt}cong%
\isanewline%
}%
\SNIP{Hybrids-Paper-Statements:thm:gml-a-app-cong+1-1}{%
\isa{{\isasymlbrakk}\isaconst{gml{\isacharunderscore}{\kern0pt}api}\ \isavar{sS}\ \isavar{sEq}\ \isavar{sMem}\ \isavar{sAll}\ \isavar{W}\ \isavar{HS}\ \isavar{ent}\ \isavar{gPi}\ \isavar{gLam}\ \isavar{gApp}{\isacharsemicolon}{\kern0pt}\ \isavar{ent}\ \isavar{{\isasymDelta}}\ {\isacharparenleft}{\kern0pt}\isavar{sEq}\ \isavar{f}\ \isavar{f{\isacharprime}{\kern0pt}}{\isacharparenright}{\kern0pt}{\isacharsemicolon}{\kern0pt}\ \isavar{ent}\ \isavar{{\isasymDelta}}\ {\isacharparenleft}{\kern0pt}\isavar{sEq}\ \isavar{x}\ \isavar{x{\isacharprime}{\kern0pt}}{\isacharparenright}{\kern0pt}{\isacharsemicolon}{\kern0pt}\ \isavar{ent}\ \isavar{{\isasymDelta}}\ {\isacharparenleft}{\kern0pt}\isavar{sS}\ {\isacharparenleft}{\kern0pt}\isavar{gApp}\ \isavar{f}\ \isavar{x}{\isacharparenright}{\kern0pt}{\isacharparenright}{\kern0pt}{\isasymrbrakk}\ {\isasymLongrightarrow}\ \isavar{ent}\ \isavar{{\isasymDelta}}\ {\isacharparenleft}{\kern0pt}\isavar{sEq}\ {\isacharparenleft}{\kern0pt}\isavar{gApp}\ \isavar{f}\ \isavar{x}{\isacharparenright}{\kern0pt}\ {\isacharparenleft}{\kern0pt}\isavar{gApp}\ \isavar{f{\isacharprime}{\kern0pt}}\ \isavar{x{\isacharprime}{\kern0pt}}{\isacharparenright}{\kern0pt}{\isacharparenright}{\kern0pt}}%
}%
\SNIP{Hybrids-Paper-Statements:thm:gml-a-app-mem+1-0}{%
\isakeywordONE{thm}\isamarkupfalse%
\ gml{\isacharunderscore}{\kern0pt}a{\isacharunderscore}{\kern0pt}app{\isacharunderscore}{\kern0pt}mem%
\isanewline%
}%
\SNIP{Hybrids-Paper-Statements:thm:gml-a-app-mem+1-1}{%
\isa{{\isasymlbrakk}\isaconst{gml{\isacharunderscore}{\kern0pt}api}\ \isavar{sS}\ \isavar{sEq}\ \isavar{sMem}\ \isavar{sAll}\ \isavar{W}\ \isavar{HS}\ \isavar{ent}\ \isavar{gPi}\ \isavar{gLam}\ \isavar{gApp}{\isacharsemicolon}{\kern0pt}\ \isaconst{wfcW}\ \isavar{W}\ \isavar{{\isasymDelta}}{\isacharsemicolon}{\kern0pt}\ \isavar{ent}\ \isavar{{\isasymDelta}}\ {\isacharparenleft}{\kern0pt}\isavar{sS}\ \isavar{a}{\isacharparenright}{\kern0pt}{\isacharsemicolon}{\kern0pt}\ \isavar{W}\ \isavar{b}{\isacharsemicolon}{\kern0pt}\ {\isasymAnd}\isabound{{\isasymDelta}{\isacharprime}{\kern0pt}}\ \isabound{x}{\isachardot}{\kern0pt}\ {\isasymlbrakk}\isaconst{wfcW}\ \isavar{W}\ \isabound{{\isasymDelta}{\isacharprime}{\kern0pt}}{\isacharsemicolon}{\kern0pt}\ {\isasymAnd}\isabound{{\isasymphi}}{\isachardot}{\kern0pt}\ \isavar{ent}\ \isavar{{\isasymDelta}}\ \isabound{{\isasymphi}}\ {\isasymLongrightarrow}\ \isavar{ent}\ \isabound{{\isasymDelta}{\isacharprime}{\kern0pt}}\ \isabound{{\isasymphi}}{\isacharsemicolon}{\kern0pt}\ \isavar{ent}\ \isabound{{\isasymDelta}{\isacharprime}{\kern0pt}}\ {\isacharparenleft}{\kern0pt}\isavar{sS}\ \isabound{x}{\isacharparenright}{\kern0pt}{\isacharsemicolon}{\kern0pt}\ \isavar{ent}\ \isabound{{\isasymDelta}{\isacharprime}{\kern0pt}}\ {\isacharparenleft}{\kern0pt}\isavar{sMem}\ \isabound{x}\ \isavar{a}{\isacharparenright}{\kern0pt}{\isasymrbrakk}\ {\isasymLongrightarrow}\ \isavar{ent}\ \isabound{{\isasymDelta}{\isacharprime}{\kern0pt}}\ {\isacharparenleft}{\kern0pt}\isavar{sS}\ {\isacharparenleft}{\kern0pt}\isaconst{bsub}\ \isabound{x}\ \isavar{b}{\isacharparenright}{\kern0pt}{\isacharparenright}{\kern0pt}{\isacharsemicolon}{\kern0pt}\ \isavar{ent}\ \isavar{{\isasymDelta}}\ {\isacharparenleft}{\kern0pt}\isavar{sMem}\ \isavar{f}\ {\isacharparenleft}{\kern0pt}\isavar{gPi}\ \isavar{a}\ \isavar{b}{\isacharparenright}{\kern0pt}{\isacharparenright}{\kern0pt}{\isacharsemicolon}{\kern0pt}\ \isavar{ent}\ \isavar{{\isasymDelta}}\ {\isacharparenleft}{\kern0pt}\isavar{sS}\ \isavar{x}{\isacharparenright}{\kern0pt}{\isacharsemicolon}{\kern0pt}\ \isavar{ent}\ \isavar{{\isasymDelta}}\ {\isacharparenleft}{\kern0pt}\isavar{sMem}\ \isavar{x}\ \isavar{a}{\isacharparenright}{\kern0pt}{\isasymrbrakk}\ {\isasymLongrightarrow}\ \isavar{ent}\ \isavar{{\isasymDelta}}\ {\isacharparenleft}{\kern0pt}\isavar{sMem}\ {\isacharparenleft}{\kern0pt}\isavar{gApp}\ \isavar{f}\ \isavar{x}{\isacharparenright}{\kern0pt}\ {\isacharparenleft}{\kern0pt}\isaconst{bsub}\ \isavar{x}\ \isavar{b}{\isacharparenright}{\kern0pt}{\isacharparenright}{\kern0pt}}%
}%
\SNIP{Hybrids-Paper-Statements:thm:gml-a-beta-eq+1-0}{%
\isakeywordONE{thm}\isamarkupfalse%
\ gml{\isacharunderscore}{\kern0pt}a{\isacharunderscore}{\kern0pt}beta{\isacharunderscore}{\kern0pt}eq%
\isanewline%
}%
\SNIP{Hybrids-Paper-Statements:thm:gml-a-beta-eq+1-1}{%
\isa{{\isasymlbrakk}\isaconst{gml{\isacharunderscore}{\kern0pt}api}\ \isavar{sS}\ \isavar{sEq}\ \isavar{sMem}\ \isavar{sAll}\ \isavar{W}\ \isavar{HS}\ \isavar{ent}\ \isavar{gPi}\ \isavar{gLam}\ \isavar{gApp}{\isacharsemicolon}{\kern0pt}\ \isaconst{wfcW}\ \isavar{W}\ \isavar{{\isasymDelta}}{\isacharsemicolon}{\kern0pt}\ \isavar{ent}\ \isavar{{\isasymDelta}}\ {\isacharparenleft}{\kern0pt}\isavar{sS}\ \isavar{a}{\isacharparenright}{\kern0pt}{\isacharsemicolon}{\kern0pt}\ \isavar{W}\ \isavar{b}{\isacharsemicolon}{\kern0pt}\ \isavar{W}\ \isavar{t}{\isacharsemicolon}{\kern0pt}\ {\isasymAnd}\isabound{{\isasymDelta}{\isacharprime}{\kern0pt}}\ \isabound{x}{\isachardot}{\kern0pt}\ {\isasymlbrakk}\isaconst{wfcW}\ \isavar{W}\ \isabound{{\isasymDelta}{\isacharprime}{\kern0pt}}{\isacharsemicolon}{\kern0pt}\ {\isasymAnd}\isabound{{\isasymphi}}{\isachardot}{\kern0pt}\ \isavar{ent}\ \isavar{{\isasymDelta}}\ \isabound{{\isasymphi}}\ {\isasymLongrightarrow}\ \isavar{ent}\ \isabound{{\isasymDelta}{\isacharprime}{\kern0pt}}\ \isabound{{\isasymphi}}{\isacharsemicolon}{\kern0pt}\ \isavar{ent}\ \isabound{{\isasymDelta}{\isacharprime}{\kern0pt}}\ {\isacharparenleft}{\kern0pt}\isavar{sS}\ \isabound{x}{\isacharparenright}{\kern0pt}{\isacharsemicolon}{\kern0pt}\ \isavar{ent}\ \isabound{{\isasymDelta}{\isacharprime}{\kern0pt}}\ {\isacharparenleft}{\kern0pt}\isavar{sMem}\ \isabound{x}\ \isavar{a}{\isacharparenright}{\kern0pt}{\isasymrbrakk}\ {\isasymLongrightarrow}\ \isavar{ent}\ \isabound{{\isasymDelta}{\isacharprime}{\kern0pt}}\ {\isacharparenleft}{\kern0pt}\isavar{sS}\ {\isacharparenleft}{\kern0pt}\isaconst{bsub}\ \isabound{x}\ \isavar{b}{\isacharparenright}{\kern0pt}{\isacharparenright}{\kern0pt}{\isacharsemicolon}{\kern0pt}\ {\isasymAnd}\isabound{{\isasymDelta}{\isacharprime}{\kern0pt}}\ \isabound{x}{\isachardot}{\kern0pt}\ {\isasymlbrakk}\isaconst{wfcW}\ \isavar{W}\ \isabound{{\isasymDelta}{\isacharprime}{\kern0pt}}{\isacharsemicolon}{\kern0pt}\ {\isasymAnd}\isabound{{\isasymphi}}{\isachardot}{\kern0pt}\ \isavar{ent}\ \isavar{{\isasymDelta}}\ \isabound{{\isasymphi}}\ {\isasymLongrightarrow}\ \isavar{ent}\ \isabound{{\isasymDelta}{\isacharprime}{\kern0pt}}\ \isabound{{\isasymphi}}{\isacharsemicolon}{\kern0pt}\ \isavar{ent}\ \isabound{{\isasymDelta}{\isacharprime}{\kern0pt}}\ {\isacharparenleft}{\kern0pt}\isavar{sS}\ \isabound{x}{\isacharparenright}{\kern0pt}{\isacharsemicolon}{\kern0pt}\ \isavar{ent}\ \isabound{{\isasymDelta}{\isacharprime}{\kern0pt}}\ {\isacharparenleft}{\kern0pt}\isavar{sMem}\ \isabound{x}\ \isavar{a}{\isacharparenright}{\kern0pt}{\isasymrbrakk}\ {\isasymLongrightarrow}\ \isavar{ent}\ \isabound{{\isasymDelta}{\isacharprime}{\kern0pt}}\ {\isacharparenleft}{\kern0pt}\isavar{sMem}\ {\isacharparenleft}{\kern0pt}\isaconst{bsub}\ \isabound{x}\ \isavar{t}{\isacharparenright}{\kern0pt}\ {\isacharparenleft}{\kern0pt}\isaconst{bsub}\ \isabound{x}\ \isavar{b}{\isacharparenright}{\kern0pt}{\isacharparenright}{\kern0pt}{\isacharsemicolon}{\kern0pt}\ \isavar{ent}\ \isavar{{\isasymDelta}}\ {\isacharparenleft}{\kern0pt}\isavar{sS}\ \isavar{x}{\isacharparenright}{\kern0pt}{\isacharsemicolon}{\kern0pt}\ \isavar{ent}\ \isavar{{\isasymDelta}}\ {\isacharparenleft}{\kern0pt}\isavar{sMem}\ \isavar{x}\ \isavar{a}{\isacharparenright}{\kern0pt}{\isasymrbrakk}\ {\isasymLongrightarrow}\ \isavar{ent}\ \isavar{{\isasymDelta}}\ {\isacharparenleft}{\kern0pt}\isavar{sEq}\ {\isacharparenleft}{\kern0pt}\isavar{gApp}\ {\isacharparenleft}{\kern0pt}\isavar{gLam}\ \isavar{a}\ \isavar{t}{\isacharparenright}{\kern0pt}\ \isavar{x}{\isacharparenright}{\kern0pt}\ {\isacharparenleft}{\kern0pt}\isaconst{bsub}\ \isavar{x}\ \isavar{t}{\isacharparenright}{\kern0pt}{\isacharparenright}{\kern0pt}}%
}%
\SNIP{Hybrids-Paper-Statements:thm:gml-a-eta+1-0}{%
\isakeywordONE{thm}\isamarkupfalse%
\ gml{\isacharunderscore}{\kern0pt}a{\isacharunderscore}{\kern0pt}eta%
\isanewline%
}%
\SNIP{Hybrids-Paper-Statements:thm:gml-a-eta+1-1}{%
\isa{{\isasymlbrakk}\isaconst{gml{\isacharunderscore}{\kern0pt}api}\ \isavar{sS}\ \isavar{sEq}\ \isavar{sMem}\ \isavar{sAll}\ \isavar{W}\ \isavar{HS}\ \isavar{ent}\ \isavar{gPi}\ \isavar{gLam}\ \isavar{gApp}{\isacharsemicolon}{\kern0pt}\ \isaconst{wfcW}\ \isavar{W}\ \isavar{{\isasymDelta}}{\isacharsemicolon}{\kern0pt}\ \isavar{ent}\ \isavar{{\isasymDelta}}\ {\isacharparenleft}{\kern0pt}\isavar{sS}\ \isavar{a}{\isacharparenright}{\kern0pt}{\isacharsemicolon}{\kern0pt}\ \isavar{W}\ \isavar{b}{\isacharsemicolon}{\kern0pt}\ {\isasymAnd}\isabound{{\isasymDelta}{\isacharprime}{\kern0pt}}\ \isabound{x}{\isachardot}{\kern0pt}\ {\isasymlbrakk}\isaconst{wfcW}\ \isavar{W}\ \isabound{{\isasymDelta}{\isacharprime}{\kern0pt}}{\isacharsemicolon}{\kern0pt}\ {\isasymAnd}\isabound{{\isasymphi}}{\isachardot}{\kern0pt}\ \isavar{ent}\ \isavar{{\isasymDelta}}\ \isabound{{\isasymphi}}\ {\isasymLongrightarrow}\ \isavar{ent}\ \isabound{{\isasymDelta}{\isacharprime}{\kern0pt}}\ \isabound{{\isasymphi}}{\isacharsemicolon}{\kern0pt}\ \isavar{ent}\ \isabound{{\isasymDelta}{\isacharprime}{\kern0pt}}\ {\isacharparenleft}{\kern0pt}\isavar{sS}\ \isabound{x}{\isacharparenright}{\kern0pt}{\isacharsemicolon}{\kern0pt}\ \isavar{ent}\ \isabound{{\isasymDelta}{\isacharprime}{\kern0pt}}\ {\isacharparenleft}{\kern0pt}\isavar{sMem}\ \isabound{x}\ \isavar{a}{\isacharparenright}{\kern0pt}{\isasymrbrakk}\ {\isasymLongrightarrow}\ \isavar{ent}\ \isabound{{\isasymDelta}{\isacharprime}{\kern0pt}}\ {\isacharparenleft}{\kern0pt}\isavar{sS}\ {\isacharparenleft}{\kern0pt}\isaconst{bsub}\ \isabound{x}\ \isavar{b}{\isacharparenright}{\kern0pt}{\isacharparenright}{\kern0pt}{\isacharsemicolon}{\kern0pt}\ \isavar{ent}\ \isavar{{\isasymDelta}}\ {\isacharparenleft}{\kern0pt}\isavar{sMem}\ \isavar{f}\ {\isacharparenleft}{\kern0pt}\isavar{gPi}\ \isavar{a}\ \isavar{b}{\isacharparenright}{\kern0pt}{\isacharparenright}{\kern0pt}{\isasymrbrakk}\ {\isasymLongrightarrow}\ \isavar{ent}\ \isavar{{\isasymDelta}}\ {\isacharparenleft}{\kern0pt}\isavar{sEq}\ {\isacharparenleft}{\kern0pt}\isavar{gLam}\ \isavar{a}\ {\isacharparenleft}{\kern0pt}\isavar{gApp}\ {\isacharparenleft}{\kern0pt}\isaconst{lift}\ {\isadigit{0}}\ {\isacharparenleft}{\kern0pt}\isaconst{Suc}\ {\isadigit{0}}{\isacharparenright}{\kern0pt}\ \isavar{f}{\isacharparenright}{\kern0pt}\ \isactrlbold v\isactrlsub {\isadigit{0}}{\isacharparenright}{\kern0pt}{\isacharparenright}{\kern0pt}\ \isavar{f}{\isacharparenright}{\kern0pt}}%
}%
\SNIP{Hybrids-Paper-Statements:thm:gml-a-lam-cong+1-0}{%
\isakeywordONE{thm}\isamarkupfalse%
\ gml{\isacharunderscore}{\kern0pt}a{\isacharunderscore}{\kern0pt}lam{\isacharunderscore}{\kern0pt}cong%
\isanewline%
}%
\SNIP{Hybrids-Paper-Statements:thm:gml-a-lam-cong+1-1}{%
\isa{{\isasymlbrakk}\isaconst{gml{\isacharunderscore}{\kern0pt}api}\ \isavar{sS}\ \isavar{sEq}\ \isavar{sMem}\ \isavar{sAll}\ \isavar{W}\ \isavar{HS}\ \isavar{ent}\ \isavar{gPi}\ \isavar{gLam}\ \isavar{gApp}{\isacharsemicolon}{\kern0pt}\ \isaconst{wfcW}\ \isavar{W}\ \isavar{{\isasymDelta}}{\isacharsemicolon}{\kern0pt}\ \isavar{ent}\ \isavar{{\isasymDelta}}\ {\isacharparenleft}{\kern0pt}\isavar{sS}\ \isavar{a}{\isacharparenright}{\kern0pt}{\isacharsemicolon}{\kern0pt}\ \isavar{W}\ \isavar{b}{\isacharsemicolon}{\kern0pt}\ \isavar{W}\ \isavar{t}{\isacharsemicolon}{\kern0pt}\ \isavar{W}\ \isavar{t{\isacharprime}{\kern0pt}}{\isacharsemicolon}{\kern0pt}\ {\isasymAnd}\isabound{{\isasymDelta}{\isacharprime}{\kern0pt}}\ \isabound{x}{\isachardot}{\kern0pt}\ {\isasymlbrakk}\isaconst{wfcW}\ \isavar{W}\ \isabound{{\isasymDelta}{\isacharprime}{\kern0pt}}{\isacharsemicolon}{\kern0pt}\ {\isasymAnd}\isabound{{\isasymphi}}{\isachardot}{\kern0pt}\ \isavar{ent}\ \isavar{{\isasymDelta}}\ \isabound{{\isasymphi}}\ {\isasymLongrightarrow}\ \isavar{ent}\ \isabound{{\isasymDelta}{\isacharprime}{\kern0pt}}\ \isabound{{\isasymphi}}{\isacharsemicolon}{\kern0pt}\ \isavar{ent}\ \isabound{{\isasymDelta}{\isacharprime}{\kern0pt}}\ {\isacharparenleft}{\kern0pt}\isavar{sS}\ \isabound{x}{\isacharparenright}{\kern0pt}{\isacharsemicolon}{\kern0pt}\ \isavar{ent}\ \isabound{{\isasymDelta}{\isacharprime}{\kern0pt}}\ {\isacharparenleft}{\kern0pt}\isavar{sMem}\ \isabound{x}\ \isavar{a}{\isacharparenright}{\kern0pt}{\isasymrbrakk}\ {\isasymLongrightarrow}\ \isavar{ent}\ \isabound{{\isasymDelta}{\isacharprime}{\kern0pt}}\ {\isacharparenleft}{\kern0pt}\isavar{sS}\ {\isacharparenleft}{\kern0pt}\isaconst{bsub}\ \isabound{x}\ \isavar{b}{\isacharparenright}{\kern0pt}{\isacharparenright}{\kern0pt}{\isacharsemicolon}{\kern0pt}\ {\isasymAnd}\isabound{{\isasymDelta}{\isacharprime}{\kern0pt}}\ \isabound{x}{\isachardot}{\kern0pt}\ {\isasymlbrakk}\isaconst{wfcW}\ \isavar{W}\ \isabound{{\isasymDelta}{\isacharprime}{\kern0pt}}{\isacharsemicolon}{\kern0pt}\ {\isasymAnd}\isabound{{\isasymphi}}{\isachardot}{\kern0pt}\ \isavar{ent}\ \isavar{{\isasymDelta}}\ \isabound{{\isasymphi}}\ {\isasymLongrightarrow}\ \isavar{ent}\ \isabound{{\isasymDelta}{\isacharprime}{\kern0pt}}\ \isabound{{\isasymphi}}{\isacharsemicolon}{\kern0pt}\ \isavar{ent}\ \isabound{{\isasymDelta}{\isacharprime}{\kern0pt}}\ {\isacharparenleft}{\kern0pt}\isavar{sS}\ \isabound{x}{\isacharparenright}{\kern0pt}{\isacharsemicolon}{\kern0pt}\ \isavar{ent}\ \isabound{{\isasymDelta}{\isacharprime}{\kern0pt}}\ {\isacharparenleft}{\kern0pt}\isavar{sMem}\ \isabound{x}\ \isavar{a}{\isacharparenright}{\kern0pt}{\isasymrbrakk}\ {\isasymLongrightarrow}\ \isavar{ent}\ \isabound{{\isasymDelta}{\isacharprime}{\kern0pt}}\ {\isacharparenleft}{\kern0pt}\isavar{sMem}\ {\isacharparenleft}{\kern0pt}\isaconst{bsub}\ \isabound{x}\ \isavar{t}{\isacharparenright}{\kern0pt}\ {\isacharparenleft}{\kern0pt}\isaconst{bsub}\ \isabound{x}\ \isavar{b}{\isacharparenright}{\kern0pt}{\isacharparenright}{\kern0pt}{\isacharsemicolon}{\kern0pt}\ {\isasymAnd}\isabound{{\isasymDelta}{\isacharprime}{\kern0pt}}\ \isabound{x}{\isachardot}{\kern0pt}\ {\isasymlbrakk}\isaconst{wfcW}\ \isavar{W}\ \isabound{{\isasymDelta}{\isacharprime}{\kern0pt}}{\isacharsemicolon}{\kern0pt}\ {\isasymAnd}\isabound{{\isasymphi}}{\isachardot}{\kern0pt}\ \isavar{ent}\ \isavar{{\isasymDelta}}\ \isabound{{\isasymphi}}\ {\isasymLongrightarrow}\ \isavar{ent}\ \isabound{{\isasymDelta}{\isacharprime}{\kern0pt}}\ \isabound{{\isasymphi}}{\isacharsemicolon}{\kern0pt}\ \isavar{ent}\ \isabound{{\isasymDelta}{\isacharprime}{\kern0pt}}\ {\isacharparenleft}{\kern0pt}\isavar{sS}\ \isabound{x}{\isacharparenright}{\kern0pt}{\isacharsemicolon}{\kern0pt}\ \isavar{ent}\ \isabound{{\isasymDelta}{\isacharprime}{\kern0pt}}\ {\isacharparenleft}{\kern0pt}\isavar{sMem}\ \isabound{x}\ \isavar{a}{\isacharparenright}{\kern0pt}{\isasymrbrakk}\ {\isasymLongrightarrow}\ \isavar{ent}\ \isabound{{\isasymDelta}{\isacharprime}{\kern0pt}}\ {\isacharparenleft}{\kern0pt}\isavar{sMem}\ {\isacharparenleft}{\kern0pt}\isaconst{bsub}\ \isabound{x}\ \isavar{t{\isacharprime}{\kern0pt}}{\isacharparenright}{\kern0pt}\ {\isacharparenleft}{\kern0pt}\isaconst{bsub}\ \isabound{x}\ \isavar{b}{\isacharparenright}{\kern0pt}{\isacharparenright}{\kern0pt}{\isacharsemicolon}{\kern0pt}\ {\isasymAnd}\isabound{{\isasymDelta}{\isacharprime}{\kern0pt}}\ \isabound{x}{\isachardot}{\kern0pt}\ {\isasymlbrakk}\isaconst{wfcW}\ \isavar{W}\ \isabound{{\isasymDelta}{\isacharprime}{\kern0pt}}{\isacharsemicolon}{\kern0pt}\ {\isasymAnd}\isabound{{\isasymphi}}{\isachardot}{\kern0pt}\ \isavar{ent}\ \isavar{{\isasymDelta}}\ \isabound{{\isasymphi}}\ {\isasymLongrightarrow}\ \isavar{ent}\ \isabound{{\isasymDelta}{\isacharprime}{\kern0pt}}\ \isabound{{\isasymphi}}{\isacharsemicolon}{\kern0pt}\ \isavar{ent}\ \isabound{{\isasymDelta}{\isacharprime}{\kern0pt}}\ {\isacharparenleft}{\kern0pt}\isavar{sS}\ \isabound{x}{\isacharparenright}{\kern0pt}{\isacharsemicolon}{\kern0pt}\ \isavar{ent}\ \isabound{{\isasymDelta}{\isacharprime}{\kern0pt}}\ {\isacharparenleft}{\kern0pt}\isavar{sMem}\ \isabound{x}\ \isavar{a}{\isacharparenright}{\kern0pt}{\isasymrbrakk}\ {\isasymLongrightarrow}\ \isavar{ent}\ \isabound{{\isasymDelta}{\isacharprime}{\kern0pt}}\ {\isacharparenleft}{\kern0pt}\isavar{sEq}\ {\isacharparenleft}{\kern0pt}\isaconst{bsub}\ \isabound{x}\ \isavar{t}{\isacharparenright}{\kern0pt}\ {\isacharparenleft}{\kern0pt}\isaconst{bsub}\ \isabound{x}\ \isavar{t{\isacharprime}{\kern0pt}}{\isacharparenright}{\kern0pt}{\isacharparenright}{\kern0pt}{\isasymrbrakk}\ {\isasymLongrightarrow}\ \isavar{ent}\ \isavar{{\isasymDelta}}\ {\isacharparenleft}{\kern0pt}\isavar{sEq}\ {\isacharparenleft}{\kern0pt}\isavar{gLam}\ \isavar{a}\ \isavar{t}{\isacharparenright}{\kern0pt}\ {\isacharparenleft}{\kern0pt}\isavar{gLam}\ \isavar{a}\ \isavar{t{\isacharprime}{\kern0pt}}{\isacharparenright}{\kern0pt}{\isacharparenright}{\kern0pt}}%
}%
\SNIP{Hybrids-Paper-Statements:thm:gml-a-lam-mem+1-0}{%
\isakeywordONE{thm}\isamarkupfalse%
\ gml{\isacharunderscore}{\kern0pt}a{\isacharunderscore}{\kern0pt}lam{\isacharunderscore}{\kern0pt}mem%
\isanewline%
}%
\SNIP{Hybrids-Paper-Statements:thm:gml-a-lam-mem+1-1}{%
\isa{{\isasymlbrakk}\isaconst{gml{\isacharunderscore}{\kern0pt}api}\ \isavar{sS}\ \isavar{sEq}\ \isavar{sMem}\ \isavar{sAll}\ \isavar{W}\ \isavar{HS}\ \isavar{ent}\ \isavar{gPi}\ \isavar{gLam}\ \isavar{gApp}{\isacharsemicolon}{\kern0pt}\ \isaconst{wfcW}\ \isavar{W}\ \isavar{{\isasymDelta}}{\isacharsemicolon}{\kern0pt}\ \isavar{ent}\ \isavar{{\isasymDelta}}\ {\isacharparenleft}{\kern0pt}\isavar{sS}\ \isavar{a}{\isacharparenright}{\kern0pt}{\isacharsemicolon}{\kern0pt}\ \isavar{W}\ \isavar{b}{\isacharsemicolon}{\kern0pt}\ \isavar{W}\ \isavar{t}{\isacharsemicolon}{\kern0pt}\ {\isasymAnd}\isabound{{\isasymDelta}{\isacharprime}{\kern0pt}}\ \isabound{x}{\isachardot}{\kern0pt}\ {\isasymlbrakk}\isaconst{wfcW}\ \isavar{W}\ \isabound{{\isasymDelta}{\isacharprime}{\kern0pt}}{\isacharsemicolon}{\kern0pt}\ {\isasymAnd}\isabound{{\isasymphi}}{\isachardot}{\kern0pt}\ \isavar{ent}\ \isavar{{\isasymDelta}}\ \isabound{{\isasymphi}}\ {\isasymLongrightarrow}\ \isavar{ent}\ \isabound{{\isasymDelta}{\isacharprime}{\kern0pt}}\ \isabound{{\isasymphi}}{\isacharsemicolon}{\kern0pt}\ \isavar{ent}\ \isabound{{\isasymDelta}{\isacharprime}{\kern0pt}}\ {\isacharparenleft}{\kern0pt}\isavar{sS}\ \isabound{x}{\isacharparenright}{\kern0pt}{\isacharsemicolon}{\kern0pt}\ \isavar{ent}\ \isabound{{\isasymDelta}{\isacharprime}{\kern0pt}}\ {\isacharparenleft}{\kern0pt}\isavar{sMem}\ \isabound{x}\ \isavar{a}{\isacharparenright}{\kern0pt}{\isasymrbrakk}\ {\isasymLongrightarrow}\ \isavar{ent}\ \isabound{{\isasymDelta}{\isacharprime}{\kern0pt}}\ {\isacharparenleft}{\kern0pt}\isavar{sS}\ {\isacharparenleft}{\kern0pt}\isaconst{bsub}\ \isabound{x}\ \isavar{b}{\isacharparenright}{\kern0pt}{\isacharparenright}{\kern0pt}{\isacharsemicolon}{\kern0pt}\ {\isasymAnd}\isabound{{\isasymDelta}{\isacharprime}{\kern0pt}}\ \isabound{x}{\isachardot}{\kern0pt}\ {\isasymlbrakk}\isaconst{wfcW}\ \isavar{W}\ \isabound{{\isasymDelta}{\isacharprime}{\kern0pt}}{\isacharsemicolon}{\kern0pt}\ {\isasymAnd}\isabound{{\isasymphi}}{\isachardot}{\kern0pt}\ \isavar{ent}\ \isavar{{\isasymDelta}}\ \isabound{{\isasymphi}}\ {\isasymLongrightarrow}\ \isavar{ent}\ \isabound{{\isasymDelta}{\isacharprime}{\kern0pt}}\ \isabound{{\isasymphi}}{\isacharsemicolon}{\kern0pt}\ \isavar{ent}\ \isabound{{\isasymDelta}{\isacharprime}{\kern0pt}}\ {\isacharparenleft}{\kern0pt}\isavar{sS}\ \isabound{x}{\isacharparenright}{\kern0pt}{\isacharsemicolon}{\kern0pt}\ \isavar{ent}\ \isabound{{\isasymDelta}{\isacharprime}{\kern0pt}}\ {\isacharparenleft}{\kern0pt}\isavar{sMem}\ \isabound{x}\ \isavar{a}{\isacharparenright}{\kern0pt}{\isasymrbrakk}\ {\isasymLongrightarrow}\ \isavar{ent}\ \isabound{{\isasymDelta}{\isacharprime}{\kern0pt}}\ {\isacharparenleft}{\kern0pt}\isavar{sMem}\ {\isacharparenleft}{\kern0pt}\isaconst{bsub}\ \isabound{x}\ \isavar{t}{\isacharparenright}{\kern0pt}\ {\isacharparenleft}{\kern0pt}\isaconst{bsub}\ \isabound{x}\ \isavar{b}{\isacharparenright}{\kern0pt}{\isacharparenright}{\kern0pt}{\isasymrbrakk}\ {\isasymLongrightarrow}\ \isavar{ent}\ \isavar{{\isasymDelta}}\ {\isacharparenleft}{\kern0pt}\isavar{sMem}\ {\isacharparenleft}{\kern0pt}\isavar{gLam}\ \isavar{a}\ \isavar{t}{\isacharparenright}{\kern0pt}\ {\isacharparenleft}{\kern0pt}\isavar{gPi}\ \isavar{a}\ \isavar{b}{\isacharparenright}{\kern0pt}{\isacharparenright}{\kern0pt}}%
}%
\SNIP{Hybrids-Paper-Statements:thm:gml-a-pi-S+1-0}{%
\isakeywordONE{thm}\isamarkupfalse%
\ gml{\isacharunderscore}{\kern0pt}a{\isacharunderscore}{\kern0pt}pi{\isacharunderscore}{\kern0pt}S%
\isanewline%
}%
\SNIP{Hybrids-Paper-Statements:thm:gml-a-pi-S+1-1}{%
\isa{{\isasymlbrakk}\isaconst{gml{\isacharunderscore}{\kern0pt}api}\ \isavar{sS}\ \isavar{sEq}\ \isavar{sMem}\ \isavar{sAll}\ \isavar{W}\ \isavar{HS}\ \isavar{ent}\ \isavar{gPi}\ \isavar{gLam}\ \isavar{gApp}{\isacharsemicolon}{\kern0pt}\ \isaconst{wfcW}\ \isavar{W}\ \isavar{{\isasymDelta}}{\isacharsemicolon}{\kern0pt}\ \isavar{ent}\ \isavar{{\isasymDelta}}\ {\isacharparenleft}{\kern0pt}\isavar{sS}\ \isavar{a}{\isacharparenright}{\kern0pt}{\isacharsemicolon}{\kern0pt}\ \isavar{W}\ \isavar{b}{\isacharsemicolon}{\kern0pt}\ {\isasymAnd}\isabound{{\isasymDelta}{\isacharprime}{\kern0pt}}\ \isabound{x}{\isachardot}{\kern0pt}\ {\isasymlbrakk}\isaconst{wfcW}\ \isavar{W}\ \isabound{{\isasymDelta}{\isacharprime}{\kern0pt}}{\isacharsemicolon}{\kern0pt}\ {\isasymAnd}\isabound{{\isasymphi}}{\isachardot}{\kern0pt}\ \isavar{ent}\ \isavar{{\isasymDelta}}\ \isabound{{\isasymphi}}\ {\isasymLongrightarrow}\ \isavar{ent}\ \isabound{{\isasymDelta}{\isacharprime}{\kern0pt}}\ \isabound{{\isasymphi}}{\isacharsemicolon}{\kern0pt}\ \isavar{ent}\ \isabound{{\isasymDelta}{\isacharprime}{\kern0pt}}\ {\isacharparenleft}{\kern0pt}\isavar{sS}\ \isabound{x}{\isacharparenright}{\kern0pt}{\isacharsemicolon}{\kern0pt}\ \isavar{ent}\ \isabound{{\isasymDelta}{\isacharprime}{\kern0pt}}\ {\isacharparenleft}{\kern0pt}\isavar{sMem}\ \isabound{x}\ \isavar{a}{\isacharparenright}{\kern0pt}{\isasymrbrakk}\ {\isasymLongrightarrow}\ \isavar{ent}\ \isabound{{\isasymDelta}{\isacharprime}{\kern0pt}}\ {\isacharparenleft}{\kern0pt}\isavar{sS}\ {\isacharparenleft}{\kern0pt}\isaconst{bsub}\ \isabound{x}\ \isavar{b}{\isacharparenright}{\kern0pt}{\isacharparenright}{\kern0pt}{\isasymrbrakk}\ {\isasymLongrightarrow}\ \isavar{ent}\ \isavar{{\isasymDelta}}\ {\isacharparenleft}{\kern0pt}\isavar{sS}\ {\isacharparenleft}{\kern0pt}\isavar{gPi}\ \isavar{a}\ \isavar{b}{\isacharparenright}{\kern0pt}{\isacharparenright}{\kern0pt}}%
}%
\SNIP{Hybrids-Paper-Statements:thm:gml-a-pi-cong+1-0}{%
\isakeywordONE{thm}\isamarkupfalse%
\ gml{\isacharunderscore}{\kern0pt}a{\isacharunderscore}{\kern0pt}pi{\isacharunderscore}{\kern0pt}cong%
\isanewline%
}%
\SNIP{Hybrids-Paper-Statements:thm:gml-a-pi-cong+1-1}{%
\isa{{\isasymlbrakk}\isaconst{gml{\isacharunderscore}{\kern0pt}api}\ \isavar{sS}\ \isavar{sEq}\ \isavar{sMem}\ \isavar{sAll}\ \isavar{W}\ \isavar{HS}\ \isavar{ent}\ \isavar{gPi}\ \isavar{gLam}\ \isavar{gApp}{\isacharsemicolon}{\kern0pt}\ \isaconst{wfcW}\ \isavar{W}\ \isavar{{\isasymDelta}}{\isacharsemicolon}{\kern0pt}\ \isavar{ent}\ \isavar{{\isasymDelta}}\ {\isacharparenleft}{\kern0pt}\isavar{sEq}\ \isavar{a}\ \isavar{a{\isacharprime}{\kern0pt}}{\isacharparenright}{\kern0pt}{\isacharsemicolon}{\kern0pt}\ \isavar{W}\ \isavar{b}{\isacharsemicolon}{\kern0pt}\ \isavar{W}\ \isavar{b{\isacharprime}{\kern0pt}}{\isacharsemicolon}{\kern0pt}\ {\isasymAnd}\isabound{{\isasymDelta}{\isacharprime}{\kern0pt}}\ \isabound{x}{\isachardot}{\kern0pt}\ {\isasymlbrakk}\isaconst{wfcW}\ \isavar{W}\ \isabound{{\isasymDelta}{\isacharprime}{\kern0pt}}{\isacharsemicolon}{\kern0pt}\ {\isasymAnd}\isabound{{\isasymphi}}{\isachardot}{\kern0pt}\ \isavar{ent}\ \isavar{{\isasymDelta}}\ \isabound{{\isasymphi}}\ {\isasymLongrightarrow}\ \isavar{ent}\ \isabound{{\isasymDelta}{\isacharprime}{\kern0pt}}\ \isabound{{\isasymphi}}{\isacharsemicolon}{\kern0pt}\ \isavar{ent}\ \isabound{{\isasymDelta}{\isacharprime}{\kern0pt}}\ {\isacharparenleft}{\kern0pt}\isavar{sS}\ \isabound{x}{\isacharparenright}{\kern0pt}{\isacharsemicolon}{\kern0pt}\ \isavar{ent}\ \isabound{{\isasymDelta}{\isacharprime}{\kern0pt}}\ {\isacharparenleft}{\kern0pt}\isavar{sMem}\ \isabound{x}\ \isavar{a}{\isacharparenright}{\kern0pt}{\isasymrbrakk}\ {\isasymLongrightarrow}\ \isavar{ent}\ \isabound{{\isasymDelta}{\isacharprime}{\kern0pt}}\ {\isacharparenleft}{\kern0pt}\isavar{sS}\ {\isacharparenleft}{\kern0pt}\isaconst{bsub}\ \isabound{x}\ \isavar{b}{\isacharparenright}{\kern0pt}{\isacharparenright}{\kern0pt}{\isacharsemicolon}{\kern0pt}\ {\isasymAnd}\isabound{{\isasymDelta}{\isacharprime}{\kern0pt}}\ \isabound{x}{\isachardot}{\kern0pt}\ {\isasymlbrakk}\isaconst{wfcW}\ \isavar{W}\ \isabound{{\isasymDelta}{\isacharprime}{\kern0pt}}{\isacharsemicolon}{\kern0pt}\ {\isasymAnd}\isabound{{\isasymphi}}{\isachardot}{\kern0pt}\ \isavar{ent}\ \isavar{{\isasymDelta}}\ \isabound{{\isasymphi}}\ {\isasymLongrightarrow}\ \isavar{ent}\ \isabound{{\isasymDelta}{\isacharprime}{\kern0pt}}\ \isabound{{\isasymphi}}{\isacharsemicolon}{\kern0pt}\ \isavar{ent}\ \isabound{{\isasymDelta}{\isacharprime}{\kern0pt}}\ {\isacharparenleft}{\kern0pt}\isavar{sS}\ \isabound{x}{\isacharparenright}{\kern0pt}{\isacharsemicolon}{\kern0pt}\ \isavar{ent}\ \isabound{{\isasymDelta}{\isacharprime}{\kern0pt}}\ {\isacharparenleft}{\kern0pt}\isavar{sMem}\ \isabound{x}\ \isavar{a{\isacharprime}{\kern0pt}}{\isacharparenright}{\kern0pt}{\isasymrbrakk}\ {\isasymLongrightarrow}\ \isavar{ent}\ \isabound{{\isasymDelta}{\isacharprime}{\kern0pt}}\ {\isacharparenleft}{\kern0pt}\isavar{sS}\ {\isacharparenleft}{\kern0pt}\isaconst{bsub}\ \isabound{x}\ \isavar{b{\isacharprime}{\kern0pt}}{\isacharparenright}{\kern0pt}{\isacharparenright}{\kern0pt}{\isacharsemicolon}{\kern0pt}\ {\isasymAnd}\isabound{{\isasymDelta}{\isacharprime}{\kern0pt}}\ \isabound{x}{\isachardot}{\kern0pt}\ {\isasymlbrakk}\isaconst{wfcW}\ \isavar{W}\ \isabound{{\isasymDelta}{\isacharprime}{\kern0pt}}{\isacharsemicolon}{\kern0pt}\ {\isasymAnd}\isabound{{\isasymphi}}{\isachardot}{\kern0pt}\ \isavar{ent}\ \isavar{{\isasymDelta}}\ \isabound{{\isasymphi}}\ {\isasymLongrightarrow}\ \isavar{ent}\ \isabound{{\isasymDelta}{\isacharprime}{\kern0pt}}\ \isabound{{\isasymphi}}{\isacharsemicolon}{\kern0pt}\ \isavar{ent}\ \isabound{{\isasymDelta}{\isacharprime}{\kern0pt}}\ {\isacharparenleft}{\kern0pt}\isavar{sS}\ \isabound{x}{\isacharparenright}{\kern0pt}{\isacharsemicolon}{\kern0pt}\ \isavar{ent}\ \isabound{{\isasymDelta}{\isacharprime}{\kern0pt}}\ {\isacharparenleft}{\kern0pt}\isavar{sMem}\ \isabound{x}\ \isavar{a}{\isacharparenright}{\kern0pt}{\isasymrbrakk}\ {\isasymLongrightarrow}\ \isavar{ent}\ \isabound{{\isasymDelta}{\isacharprime}{\kern0pt}}\ {\isacharparenleft}{\kern0pt}\isavar{sEq}\ {\isacharparenleft}{\kern0pt}\isaconst{bsub}\ \isabound{x}\ \isavar{b}{\isacharparenright}{\kern0pt}\ {\isacharparenleft}{\kern0pt}\isaconst{bsub}\ \isabound{x}\ \isavar{b{\isacharprime}{\kern0pt}}{\isacharparenright}{\kern0pt}{\isacharparenright}{\kern0pt}{\isasymrbrakk}\ {\isasymLongrightarrow}\ \isavar{ent}\ \isavar{{\isasymDelta}}\ {\isacharparenleft}{\kern0pt}\isavar{sEq}\ {\isacharparenleft}{\kern0pt}\isavar{gPi}\ \isavar{a}\ \isavar{b}{\isacharparenright}{\kern0pt}\ {\isacharparenleft}{\kern0pt}\isavar{gPi}\ \isavar{a{\isacharprime}{\kern0pt}}\ \isavar{b{\isacharprime}{\kern0pt}}{\isacharparenright}{\kern0pt}{\isacharparenright}{\kern0pt}}%
}%
\SNIP{Hybrids-Paper-Statements:context:gml-fu+1-0}{%
\isakeywordONE{context}\isamarkupfalse%
\ gml{\isacharunderscore}{\kern0pt}fu%
}%
\SNIP{Hybrids-Paper-Statements:thm:gml-a-u-fin+1-0}{%
\isakeywordONE{thm}\isamarkupfalse%
\ gml{\isacharunderscore}{\kern0pt}a{\isacharunderscore}{\kern0pt}u{\isacharunderscore}{\kern0pt}fin%
\isanewline%
}%
\SNIP{Hybrids-Paper-Statements:thm:gml-a-u-fin+1-1}{%
\isa{{\isasymlbrakk}\isaconst{gml{\isacharunderscore}{\kern0pt}fu}\ \isavar{sS}\ \isavar{sEq}\ \isavar{sMem}\ \isavar{sAll}\ \isavar{W}\ \isavar{HS}\ \isavar{ent}\ \isavar{gPi}\ \isavar{gSig}\ \isavar{gPlus}\ \isavar{gId}\ \isavar{gFin}\ \isavar{gNat}\ \isavar{gLam}\ \isavar{gApp}\ \isavar{gPair}\ \isavar{gSpl}\ \isavar{gInl}\ \isavar{gInr}\ \isavar{gCase}\ \isavar{gRefl}\ \isavar{gFinEl}\ \isavar{gFinRec}\ \isavar{gZero}\ \isavar{gSuc}\ \isavar{gRec}\ \isavar{gBase}\ \isavar{gU}{\isacharsemicolon}{\kern0pt}\ \isaconst{wfcW}\ \isavar{W}\ \isavar{{\isasymDelta}}{\isacharsemicolon}{\kern0pt}\ {\isasymAnd}\isabound{{\isasymphi}}{\isachardot}{\kern0pt}\ \isavar{ent}\ \isavar{gBase}\ \isabound{{\isasymphi}}\ {\isasymLongrightarrow}\ \isavar{ent}\ \isavar{{\isasymDelta}}\ \isabound{{\isasymphi}}{\isasymrbrakk}\ {\isasymLongrightarrow}\ \isavar{ent}\ \isavar{{\isasymDelta}}\ {\isacharparenleft}{\kern0pt}\isavar{sMem}\ {\isacharparenleft}{\kern0pt}\isavar{gFin}\ \isavar{k}{\isacharparenright}{\kern0pt}\ \isavar{gU}{\isacharparenright}{\kern0pt}}%
}%
\SNIP{Hybrids-Paper-Statements:thm:gml-a-u-pi+1-0}{%
\isakeywordONE{thm}\isamarkupfalse%
\ gml{\isacharunderscore}{\kern0pt}a{\isacharunderscore}{\kern0pt}u{\isacharunderscore}{\kern0pt}pi%
\isanewline%
}%
\SNIP{Hybrids-Paper-Statements:thm:gml-a-u-pi+1-1}{%
\isa{{\isasymlbrakk}\isaconst{gml{\isacharunderscore}{\kern0pt}fu}\ \isavar{sS}\ \isavar{sEq}\ \isavar{sMem}\ \isavar{sAll}\ \isavar{W}\ \isavar{HS}\ \isavar{ent}\ \isavar{gPi}\ \isavar{gSig}\ \isavar{gPlus}\ \isavar{gId}\ \isavar{gFin}\ \isavar{gNat}\ \isavar{gLam}\ \isavar{gApp}\ \isavar{gPair}\ \isavar{gSpl}\ \isavar{gInl}\ \isavar{gInr}\ \isavar{gCase}\ \isavar{gRefl}\ \isavar{gFinEl}\ \isavar{gFinRec}\ \isavar{gZero}\ \isavar{gSuc}\ \isavar{gRec}\ \isavar{gBase}\ \isavar{gU}{\isacharsemicolon}{\kern0pt}\ \isaconst{wfcW}\ \isavar{W}\ \isavar{{\isasymDelta}}{\isacharsemicolon}{\kern0pt}\ {\isasymAnd}\isabound{{\isasymphi}}{\isachardot}{\kern0pt}\ \isavar{ent}\ \isavar{gBase}\ \isabound{{\isasymphi}}\ {\isasymLongrightarrow}\ \isavar{ent}\ \isavar{{\isasymDelta}}\ \isabound{{\isasymphi}}{\isacharsemicolon}{\kern0pt}\ \isavar{ent}\ \isavar{{\isasymDelta}}\ {\isacharparenleft}{\kern0pt}\isavar{sMem}\ \isavar{a}\ \isavar{gU}{\isacharparenright}{\kern0pt}{\isacharsemicolon}{\kern0pt}\ \isavar{W}\ \isavar{b}{\isacharsemicolon}{\kern0pt}\ {\isasymAnd}\isabound{{\isasymDelta}{\isacharprime}{\kern0pt}}\ \isabound{x}{\isachardot}{\kern0pt}\ {\isasymlbrakk}\isaconst{wfcW}\ \isavar{W}\ \isabound{{\isasymDelta}{\isacharprime}{\kern0pt}}{\isacharsemicolon}{\kern0pt}\ {\isasymAnd}\isabound{{\isasymphi}}{\isachardot}{\kern0pt}\ \isavar{ent}\ \isavar{{\isasymDelta}}\ \isabound{{\isasymphi}}\ {\isasymLongrightarrow}\ \isavar{ent}\ \isabound{{\isasymDelta}{\isacharprime}{\kern0pt}}\ \isabound{{\isasymphi}}{\isacharsemicolon}{\kern0pt}\ \isavar{ent}\ \isabound{{\isasymDelta}{\isacharprime}{\kern0pt}}\ {\isacharparenleft}{\kern0pt}\isavar{sS}\ \isabound{x}{\isacharparenright}{\kern0pt}{\isacharsemicolon}{\kern0pt}\ \isavar{ent}\ \isabound{{\isasymDelta}{\isacharprime}{\kern0pt}}\ {\isacharparenleft}{\kern0pt}\isavar{sMem}\ \isabound{x}\ \isavar{a}{\isacharparenright}{\kern0pt}{\isasymrbrakk}\ {\isasymLongrightarrow}\ \isavar{ent}\ \isabound{{\isasymDelta}{\isacharprime}{\kern0pt}}\ {\isacharparenleft}{\kern0pt}\isavar{sMem}\ {\isacharparenleft}{\kern0pt}\isaconst{bsub}\ \isabound{x}\ \isavar{b}{\isacharparenright}{\kern0pt}\ \isavar{gU}{\isacharparenright}{\kern0pt}{\isasymrbrakk}\ {\isasymLongrightarrow}\ \isavar{ent}\ \isavar{{\isasymDelta}}\ {\isacharparenleft}{\kern0pt}\isavar{sMem}\ {\isacharparenleft}{\kern0pt}\isavar{gPi}\ \isavar{a}\ \isavar{b}{\isacharparenright}{\kern0pt}\ \isavar{gU}{\isacharparenright}{\kern0pt}}%
}%
\SNIP{Hybrids-Paper-Statements:context:gml-jsig+1-0}{%
\isakeywordONE{context}\isamarkupfalse%
\ gml{\isacharunderscore}{\kern0pt}jsig%
}%
\SNIP{Hybrids-Paper-Statements:thm:gml-c-WT+1-0}{%
\isakeywordONE{thm}\isamarkupfalse%
\ gml{\isacharunderscore}{\kern0pt}c{\isacharunderscore}{\kern0pt}WT%
\isanewline%
}%
\SNIP{Hybrids-Paper-Statements:thm:gml-c-WT+1-1}{%
\isa{{\isasymlbrakk}\isaconst{gml{\isacharunderscore}{\kern0pt}jsig}\ \isavar{sS}\ \isavar{sEq}\ \isavar{sMem}\ \isavar{sAll}\ \isavar{W}\ \isavar{HS}\ \isavar{ent}\ \isavar{cT}\ \isavar{cO}\ \isavar{jsT}\ \isavar{jsO}\ \isavar{jV}\ \isavar{jlT}\ \isavar{jlO}\ \isavar{jiT}\ \isavar{jiO}\ \isavar{ji{\isadigit{2}}O}\ \isavar{gU}{\isacharsemicolon}{\kern0pt}\ {\isasymforall}\isabound{i}{\isachardot}{\kern0pt}\ \isavar{W}\ {\isacharparenleft}{\kern0pt}\isavar{{\isasymtau}}\ \isabound{i}{\isacharparenright}{\kern0pt}{\isacharsemicolon}{\kern0pt}\ \isavar{W}\ \isavar{u}{\isasymrbrakk}\ {\isasymLongrightarrow}\ \isavar{W}\ {\isacharparenleft}{\kern0pt}\isavar{cT}\ \isavar{{\isasymtau}}\ \isavar{u}\ \isavar{A}{\isacharparenright}{\kern0pt}}%
}%
\SNIP{Hybrids-Paper-Statements:thm:gml-c-ext-bsub+1-0}{%
\isakeywordONE{thm}\isamarkupfalse%
\ gml{\isacharunderscore}{\kern0pt}c{\isacharunderscore}{\kern0pt}ext{\isacharunderscore}{\kern0pt}bsub%
\isanewline%
}%
\SNIP{Hybrids-Paper-Statements:thm:gml-c-ext-bsub+1-1}{%
\isa{\isaconst{gml{\isacharunderscore}{\kern0pt}jsig}\ \isavar{sS}\ \isavar{sEq}\ \isavar{sMem}\ \isavar{sAll}\ \isavar{W}\ \isavar{HS}\ \isavar{ent}\ \isavar{cT}\ \isavar{cO}\ \isavar{jsT}\ \isavar{jsO}\ \isavar{jV}\ \isavar{jlT}\ \isavar{jlO}\ \isavar{jiT}\ \isavar{jiO}\ \isavar{ji{\isadigit{2}}O}\ \isavar{gU}\ {\isasymLongrightarrow}\ \isavar{cT}\ {\isacharparenleft}{\kern0pt}\isaconst{case{\isacharunderscore}{\kern0pt}nat}\ \isavar{x}\ \isavar{{\isasymtau}}{\isacharparenright}{\kern0pt}\ \isavar{u}\ \isavar{B}\ {\isacharequal}{\kern0pt}\ \isaconst{bsub}\ \isavar{x}\ {\isacharparenleft}{\kern0pt}\isavar{cT}\ {\isacharparenleft}{\kern0pt}\isaconst{subf{\isacharunderscore}{\kern0pt}lift}\ {\isadigit{0}}\ {\isacharparenleft}{\kern0pt}\isaconst{Suc}\ {\isadigit{0}}{\isacharparenright}{\kern0pt}\ \isavar{{\isasymtau}}{\isacharparenright}{\kern0pt}\ {\isacharparenleft}{\kern0pt}\isaconst{lift}\ {\isadigit{0}}\ {\isacharparenleft}{\kern0pt}\isaconst{Suc}\ {\isadigit{0}}{\isacharparenright}{\kern0pt}\ \isavar{u}{\isacharparenright}{\kern0pt}\ \isavar{B}{\isacharparenright}{\kern0pt}\isasep\isanewline%
}%
\SNIP{Hybrids-Paper-Statements:thm:gml-c-ext-bsub+1-2}{%
\isaconst{gml{\isacharunderscore}{\kern0pt}jsig}\ \isavar{sS}\ \isavar{sEq}\ \isavar{sMem}\ \isavar{sAll}\ \isavar{W}\ \isavar{HS}\ \isavar{ent}\ \isavar{cT}\ \isavar{cO}\ \isavar{jsT}\ \isavar{jsO}\ \isavar{jV}\ \isavar{jlT}\ \isavar{jlO}\ \isavar{jiT}\ \isavar{jiO}\ \isavar{ji{\isadigit{2}}O}\ \isavar{gU}\ {\isasymLongrightarrow}\ \isavar{cO}\ {\isacharparenleft}{\kern0pt}\isaconst{case{\isacharunderscore}{\kern0pt}nat}\ \isavar{x}\ \isavar{{\isasymtau}}{\isacharparenright}{\kern0pt}\ \isavar{u}\ \isavar{b}\ {\isacharequal}{\kern0pt}\ \isaconst{bsub}\ \isavar{x}\ {\isacharparenleft}{\kern0pt}\isavar{cO}\ {\isacharparenleft}{\kern0pt}\isaconst{subf{\isacharunderscore}{\kern0pt}lift}\ {\isadigit{0}}\ {\isacharparenleft}{\kern0pt}\isaconst{Suc}\ {\isadigit{0}}{\isacharparenright}{\kern0pt}\ \isavar{{\isasymtau}}{\isacharparenright}{\kern0pt}\ {\isacharparenleft}{\kern0pt}\isaconst{lift}\ {\isadigit{0}}\ {\isacharparenleft}{\kern0pt}\isaconst{Suc}\ {\isadigit{0}}{\isacharparenright}{\kern0pt}\ \isavar{u}{\isacharparenright}{\kern0pt}\ \isavar{b}{\isacharparenright}{\kern0pt}}%
}%
\SNIP{Hybrids-Paper-Statements:thm:gml-c-liftT+1-0}{%
\isakeywordONE{thm}\isamarkupfalse%
\ gml{\isacharunderscore}{\kern0pt}c{\isacharunderscore}{\kern0pt}liftT%
\isanewline%
}%
\SNIP{Hybrids-Paper-Statements:thm:gml-c-liftT+1-1}{%
\isa{\isaconst{gml{\isacharunderscore}{\kern0pt}jsig}\ \isavar{sS}\ \isavar{sEq}\ \isavar{sMem}\ \isavar{sAll}\ \isavar{W}\ \isavar{HS}\ \isavar{ent}\ \isavar{cT}\ \isavar{cO}\ \isavar{jsT}\ \isavar{jsO}\ \isavar{jV}\ \isavar{jlT}\ \isavar{jlO}\ \isavar{jiT}\ \isavar{jiO}\ \isavar{ji{\isadigit{2}}O}\ \isavar{gU}\ {\isasymLongrightarrow}\ \isavar{cT}\ \isavar{{\isasymtau}}\ \isavar{u}\ {\isacharparenleft}{\kern0pt}\isavar{jlT}\ \isavar{A}{\isacharparenright}{\kern0pt}\ {\isacharequal}{\kern0pt}\ \isavar{cT}\ {\isacharparenleft}{\kern0pt}{\isasymlambda}\isabound{i}{\isachardot}{\kern0pt}\ \isavar{{\isasymtau}}\ {\isacharparenleft}{\kern0pt}\isaconst{Suc}\ \isabound{i}{\isacharparenright}{\kern0pt}{\isacharparenright}{\kern0pt}\ \isavar{u}\ \isavar{A}}%
}%
\SNIP{Hybrids-Paper-Statements:thm:gml-c-subT+1-0}{%
\isakeywordONE{thm}\isamarkupfalse%
\ gml{\isacharunderscore}{\kern0pt}c{\isacharunderscore}{\kern0pt}subT%
\isanewline%
}%
\SNIP{Hybrids-Paper-Statements:thm:gml-c-subT+1-1}{%
\isa{\isaconst{gml{\isacharunderscore}{\kern0pt}jsig}\ \isavar{sS}\ \isavar{sEq}\ \isavar{sMem}\ \isavar{sAll}\ \isavar{W}\ \isavar{HS}\ \isavar{ent}\ \isavar{cT}\ \isavar{cO}\ \isavar{jsT}\ \isavar{jsO}\ \isavar{jV}\ \isavar{jlT}\ \isavar{jlO}\ \isavar{jiT}\ \isavar{jiO}\ \isavar{ji{\isadigit{2}}O}\ \isavar{gU}\ {\isasymLongrightarrow}\ \isavar{cT}\ \isavar{{\isasymtau}}\ \isavar{u}\ {\isacharparenleft}{\kern0pt}\isavar{jsT}\ \isavar{{\isasymsigma}}\ \isavar{A}{\isacharparenright}{\kern0pt}\ {\isacharequal}{\kern0pt}\ \isavar{cT}\ {\isacharparenleft}{\kern0pt}{\isasymlambda}\isabound{i}{\isachardot}{\kern0pt}\ \isavar{cO}\ \isavar{{\isasymtau}}\ \isavar{u}\ {\isacharparenleft}{\kern0pt}\isavar{{\isasymsigma}}\ \isabound{i}{\isacharparenright}{\kern0pt}{\isacharparenright}{\kern0pt}\ \isavar{u}\ \isavar{A}}%
}%
\SNIP{Hybrids-Paper-Statements:thm:gml-c-subfT+1-0}{%
\isakeywordONE{thm}\isamarkupfalse%
\ gml{\isacharunderscore}{\kern0pt}c{\isacharunderscore}{\kern0pt}subfT%
\isanewline%
}%
\SNIP{Hybrids-Paper-Statements:thm:gml-c-subfT+1-1}{%
\isa{\isaconst{gml{\isacharunderscore}{\kern0pt}jsig}\ \isavar{sS}\ \isavar{sEq}\ \isavar{sMem}\ \isavar{sAll}\ \isavar{W}\ \isavar{HS}\ \isavar{ent}\ \isavar{cT}\ \isavar{cO}\ \isavar{jsT}\ \isavar{jsO}\ \isavar{jV}\ \isavar{jlT}\ \isavar{jlO}\ \isavar{jiT}\ \isavar{jiO}\ \isavar{ji{\isadigit{2}}O}\ \isavar{gU}\ {\isasymLongrightarrow}\ \isavar{{\isasymrho}}\ {\isasymdownharpoonleft}\ \isavar{cT}\ \isavar{{\isasymtau}}\ \isavar{u}\ \isavar{A}\ {\isacharequal}{\kern0pt}\ \isavar{cT}\ {\isacharparenleft}{\kern0pt}{\isasymlambda}\isabound{i}{\isachardot}{\kern0pt}\ \isavar{{\isasymrho}}\ {\isasymdownharpoonleft}\ \isavar{{\isasymtau}}\ \isabound{i}{\isacharparenright}{\kern0pt}\ {\isacharparenleft}{\kern0pt}\isavar{{\isasymrho}}\ {\isasymdownharpoonleft}\ \isavar{u}{\isacharparenright}{\kern0pt}\ \isavar{A}}%
}%
\SNIP{Hybrids-Paper-Statements:thm:gml-c-var+1-0}{%
\isakeywordONE{thm}\isamarkupfalse%
\ gml{\isacharunderscore}{\kern0pt}c{\isacharunderscore}{\kern0pt}var%
\isanewline%
}%
\SNIP{Hybrids-Paper-Statements:thm:gml-c-var+1-1}{%
\isa{\isaconst{gml{\isacharunderscore}{\kern0pt}jsig}\ \isavar{sS}\ \isavar{sEq}\ \isavar{sMem}\ \isavar{sAll}\ \isavar{W}\ \isavar{HS}\ \isavar{ent}\ \isavar{cT}\ \isavar{cO}\ \isavar{jsT}\ \isavar{jsO}\ \isavar{jV}\ \isavar{jlT}\ \isavar{jlO}\ \isavar{jiT}\ \isavar{jiO}\ \isavar{ji{\isadigit{2}}O}\ \isavar{gU}\ {\isasymLongrightarrow}\ \isavar{cO}\ \isavar{{\isasymtau}}\ \isavar{u}\ {\isacharparenleft}{\kern0pt}\isavar{jV}\ \isavar{i}{\isacharparenright}{\kern0pt}\ {\isacharequal}{\kern0pt}\ \isavar{{\isasymtau}}\ \isavar{i}}%
}%
\SNIP{Hybrids-Paper-Statements:thm:gml-eqMor-ok+1-0}{%
\isakeywordONE{thm}\isamarkupfalse%
\ gml{\isacharunderscore}{\kern0pt}eqMor{\isacharunderscore}{\kern0pt}ok%
\isanewline%
}%
\SNIP{Hybrids-Paper-Statements:thm:gml-eqMor-ok+1-1}{%
\isa{{\isasymlbrakk}\isaconst{gml{\isacharunderscore}{\kern0pt}jsig}\ \isavar{sS}\ \isavar{sEq}\ \isavar{sMem}\ \isavar{sAll}\ \isavar{W}\ \isavar{HS}\ \isavar{ent}\ \isavar{cT}\ \isavar{cO}\ \isavar{jsT}\ \isavar{jsO}\ \isavar{jV}\ \isavar{jlT}\ \isavar{jlO}\ \isavar{jiT}\ \isavar{jiO}\ \isavar{ji{\isadigit{2}}O}\ \isavar{gU}{\isacharsemicolon}{\kern0pt}\ \isavar{k}\ {\isasymle}\ \isaconst{length}\ \isavar{{\isasymGamma}}{\isacharsemicolon}{\kern0pt}\ \isaconst{gml{\isacharunderscore}{\kern0pt}jsig{\isachardot}{\kern0pt}gml{\isacharunderscore}{\kern0pt}Mor}\ \isavar{sS}\ \isavar{sMem}\ \isavar{W}\ \isavar{ent}\ \isavar{cT}\ \isavar{cO}\ \isavar{gU}\ \isavar{gBase}\ \isavar{{\isasymDelta}}\ {\isacharparenleft}{\kern0pt}{\isasymlambda}\isabound{i}{\isachardot}{\kern0pt}\ \isavar{{\isasymsigma}}\ {\isacharparenleft}{\kern0pt}\isavar{k}\ {\isacharplus}{\kern0pt}\ \isabound{i}{\isacharparenright}{\kern0pt}{\isacharparenright}{\kern0pt}\ {\isacharparenleft}{\kern0pt}\isaconst{drop}\ \isavar{k}\ \isavar{{\isasymGamma}}{\isacharparenright}{\kern0pt}{\isacharsemicolon}{\kern0pt}\ {\isasymAnd}\isabound{i}{\isachardot}{\kern0pt}\ \isabound{i}\ {\isacharless}{\kern0pt}\ \isavar{k}\ {\isasymLongrightarrow}\ \isaconst{gml{\isacharunderscore}{\kern0pt}jsig{\isachardot}{\kern0pt}gml{\isacharunderscore}{\kern0pt}ElEq}\ \isavar{sS}\ \isavar{sEq}\ \isavar{sMem}\ \isavar{W}\ \isavar{ent}\ \isavar{cT}\ \isavar{cO}\ \isavar{gU}\ \isavar{gBase}\ \isavar{{\isasymDelta}}\ {\isacharparenleft}{\kern0pt}\isavar{{\isasymsigma}}\ \isabound{i}{\isacharparenright}{\kern0pt}\ {\isacharparenleft}{\kern0pt}\isavar{{\isasymsigma}{\isacharprime}{\kern0pt}}\ \isabound{i}{\isacharparenright}{\kern0pt}\ {\isacharparenleft}{\kern0pt}\isavar{jsT}\ {\isacharparenleft}{\kern0pt}{\isasymlambda}\isabound{j}{\isachardot}{\kern0pt}\ \isavar{{\isasymsigma}}\ {\isacharparenleft}{\kern0pt}\isaconst{Suc}\ {\isacharparenleft}{\kern0pt}\isabound{i}\ {\isacharplus}{\kern0pt}\ \isabound{j}{\isacharparenright}{\kern0pt}{\isacharparenright}{\kern0pt}{\isacharparenright}{\kern0pt}\ {\isacharparenleft}{\kern0pt}\isavar{{\isasymGamma}}\ {\isacharbang}{\kern0pt}\ \isabound{i}{\isacharparenright}{\kern0pt}{\isacharparenright}{\kern0pt}{\isacharsemicolon}{\kern0pt}\ \isaconst{gml{\isacharunderscore}{\kern0pt}jsig{\isachardot}{\kern0pt}gml{\isacharunderscore}{\kern0pt}ok}\ \isavar{sS}\ \isavar{sMem}\ \isavar{W}\ \isavar{ent}\ \isavar{cT}\ \isavar{gU}\ \isavar{gBase}\ \isavar{{\isasymTheta}}\ \isavar{{\isasymtau}}\ \isavar{{\isasymDelta}}{\isasymrbrakk}\ {\isasymLongrightarrow}\ \isaconst{gml{\isacharunderscore}{\kern0pt}jsig{\isachardot}{\kern0pt}gml{\isacharunderscore}{\kern0pt}ok}\ \isavar{sS}\ \isavar{sMem}\ \isavar{W}\ \isavar{ent}\ \isavar{cT}\ \isavar{gU}\ \isavar{gBase}\ \isavar{{\isasymTheta}}\ {\isacharparenleft}{\kern0pt}{\isasymlambda}\isabound{i}{\isachardot}{\kern0pt}\ \isavar{cO}\ \isavar{{\isasymtau}}\ \isavar{gU}\ {\isacharparenleft}{\kern0pt}\isavar{{\isasymsigma}}\ \isabound{i}{\isacharparenright}{\kern0pt}{\isacharparenright}{\kern0pt}\ \isavar{{\isasymGamma}}}%
}%
\SNIP{Hybrids-Paper-Statements:thm:gml-leib-chain+1-0}{%
\isakeywordONE{thm}\isamarkupfalse%
\ gml{\isacharunderscore}{\kern0pt}leib{\isacharunderscore}{\kern0pt}chain%
\isanewline%
}%
\SNIP{Hybrids-Paper-Statements:thm:gml-leib-chain+1-1}{%
\isa{{\isasymlbrakk}\isaconst{gml{\isacharunderscore}{\kern0pt}jsig}\ \isavar{sS}\ \isavar{sEq}\ \isavar{sMem}\ \isavar{sAll}\ \isavar{W}\ \isavar{HS}\ \isavar{ent}\ \isavar{cT}\ \isavar{cO}\ \isavar{jsT}\ \isavar{jsO}\ \isavar{jV}\ \isavar{jlT}\ \isavar{jlO}\ \isavar{jiT}\ \isavar{jiO}\ \isavar{ji{\isadigit{2}}O}\ \isavar{gU}{\isacharsemicolon}{\kern0pt}\ {\isasymAnd}\isabound{f}\ \isabound{m}\ \isabound{x}\ \isabound{x{\isacharprime}{\kern0pt}}\ \isabound{X}{\isachardot}{\kern0pt}\ {\isasymlbrakk}\isavar{ent}\ \isavar{{\isasymTheta}}\ {\isacharparenleft}{\kern0pt}\isavar{sEq}\ \isabound{x}\ \isabound{x{\isacharprime}{\kern0pt}}{\isacharparenright}{\kern0pt}{\isacharsemicolon}{\kern0pt}\ \isavar{ent}\ \isavar{{\isasymTheta}}\ {\isacharparenleft}{\kern0pt}\isavar{sEq}\ \isabound{X}\ {\isacharparenleft}{\kern0pt}\isavar{G}\ {\isacharparenleft}{\kern0pt}\isabound{f}{\isacharparenleft}{\kern0pt}\isabound{m}\ {\isacharcolon}{\kern0pt}{\isacharequal}{\kern0pt}\ \isabound{x}{\isacharparenright}{\kern0pt}{\isacharparenright}{\kern0pt}{\isacharparenright}{\kern0pt}{\isacharparenright}{\kern0pt}{\isacharsemicolon}{\kern0pt}\ \isavar{W}\ \isabound{X}{\isacharsemicolon}{\kern0pt}\ {\isasymforall}\isabound{i}{\isachardot}{\kern0pt}\ \isavar{W}\ {\isacharparenleft}{\kern0pt}\isabound{f}\ \isabound{i}{\isacharparenright}{\kern0pt}{\isasymrbrakk}\ {\isasymLongrightarrow}\ \isavar{ent}\ \isavar{{\isasymTheta}}\ {\isacharparenleft}{\kern0pt}\isavar{sEq}\ \isabound{X}\ {\isacharparenleft}{\kern0pt}\isavar{G}\ {\isacharparenleft}{\kern0pt}\isabound{f}{\isacharparenleft}{\kern0pt}\isabound{m}\ {\isacharcolon}{\kern0pt}{\isacharequal}{\kern0pt}\ \isabound{x{\isacharprime}{\kern0pt}}{\isacharparenright}{\kern0pt}{\isacharparenright}{\kern0pt}{\isacharparenright}{\kern0pt}{\isacharparenright}{\kern0pt}{\isacharsemicolon}{\kern0pt}\ \isavar{ent}\ \isavar{{\isasymTheta}}\ {\isacharparenleft}{\kern0pt}\isavar{sS}\ {\isacharparenleft}{\kern0pt}\isavar{G}\ \isavar{{\isasymrho}}{\isacharparenright}{\kern0pt}{\isacharparenright}{\kern0pt}{\isacharsemicolon}{\kern0pt}\ {\isasymforall}\isabound{i}{\isachardot}{\kern0pt}\ \isavar{W}\ {\isacharparenleft}{\kern0pt}\isavar{{\isasymrho}}\ \isabound{i}{\isacharparenright}{\kern0pt}{\isacharsemicolon}{\kern0pt}\ {\isasymforall}\isabound{i}{\isachardot}{\kern0pt}\ \isavar{W}\ {\isacharparenleft}{\kern0pt}\isavar{{\isasymrho}{\isacharprime}{\kern0pt}}\ \isabound{i}{\isacharparenright}{\kern0pt}{\isacharsemicolon}{\kern0pt}\ {\isasymAnd}\isabound{i}{\isachardot}{\kern0pt}\ \isabound{i}\ {\isacharless}{\kern0pt}\ \isavar{k}\ {\isasymLongrightarrow}\ \isavar{ent}\ \isavar{{\isasymTheta}}\ {\isacharparenleft}{\kern0pt}\isavar{sEq}\ {\isacharparenleft}{\kern0pt}\isavar{{\isasymrho}}\ \isabound{i}{\isacharparenright}{\kern0pt}\ {\isacharparenleft}{\kern0pt}\isavar{{\isasymrho}{\isacharprime}{\kern0pt}}\ \isabound{i}{\isacharparenright}{\kern0pt}{\isacharparenright}{\kern0pt}{\isacharsemicolon}{\kern0pt}\ {\isasymAnd}\isabound{i}{\isachardot}{\kern0pt}\ \isavar{k}\ {\isasymle}\ \isabound{i}\ {\isasymLongrightarrow}\ \isavar{{\isasymrho}{\isacharprime}{\kern0pt}}\ \isabound{i}\ {\isacharequal}{\kern0pt}\ \isavar{{\isasymrho}}\ \isabound{i}{\isasymrbrakk}\ {\isasymLongrightarrow}\ \isavar{ent}\ \isavar{{\isasymTheta}}\ {\isacharparenleft}{\kern0pt}\isavar{sEq}\ {\isacharparenleft}{\kern0pt}\isavar{G}\ \isavar{{\isasymrho}}{\isacharparenright}{\kern0pt}\ {\isacharparenleft}{\kern0pt}\isavar{G}\ \isavar{{\isasymrho}{\isacharprime}{\kern0pt}}{\isacharparenright}{\kern0pt}{\isacharparenright}{\kern0pt}}%
}%
\SNIP{Hybrids-Paper-Statements:thm:gml-s-general+1-0}{%
\isakeywordONE{thm}\isamarkupfalse%
\ gml{\isacharunderscore}{\kern0pt}s{\isacharunderscore}{\kern0pt}general%
\isanewline%
}%
\SNIP{Hybrids-Paper-Statements:thm:gml-s-general+1-1}{%
\isa{{\isasymlbrakk}\isaconst{gml{\isacharunderscore}{\kern0pt}jsig}\ \isavar{sS}\ \isavar{sEq}\ \isavar{sMem}\ \isavar{sAll}\ \isavar{W}\ \isavar{HS}\ \isavar{ent}\ \isavar{cT}\ \isavar{cO}\ \isavar{jsT}\ \isavar{jsO}\ \isavar{jV}\ \isavar{jlT}\ \isavar{jlO}\ \isavar{jiT}\ \isavar{jiO}\ \isavar{ji{\isadigit{2}}O}\ \isavar{gU}{\isacharsemicolon}{\kern0pt}\ \isaconst{gml{\isacharunderscore}{\kern0pt}jsig{\isachardot}{\kern0pt}gml{\isacharunderscore}{\kern0pt}Ty}\ \isavar{sS}\ \isavar{sMem}\ \isavar{W}\ \isavar{ent}\ \isavar{cT}\ \isavar{gU}\ \isavar{gBase}\ \isavar{{\isasymGamma}}\ \isavar{A}{\isasymrbrakk}\ {\isasymLongrightarrow}\ \isaconst{gml{\isacharunderscore}{\kern0pt}jsig{\isachardot}{\kern0pt}gml{\isacharunderscore}{\kern0pt}El}\ \isavar{sS}\ \isavar{sMem}\ \isavar{W}\ \isavar{ent}\ \isavar{cT}\ \isavar{cO}\ \isavar{gU}\ \isavar{gBase}\ {\isacharparenleft}{\kern0pt}\isavar{A}\ {\isacharhash}{\kern0pt}\ \isavar{{\isasymGamma}}{\isacharparenright}{\kern0pt}\ {\isacharparenleft}{\kern0pt}\isavar{jV}\ {\isadigit{0}}{\isacharparenright}{\kern0pt}\ {\isacharparenleft}{\kern0pt}\isavar{jlT}\ \isavar{A}{\isacharparenright}{\kern0pt}\isasep\isanewline%
}%
\SNIP{Hybrids-Paper-Statements:thm:gml-s-general+1-2}{%
{\isasymlbrakk}\isaconst{gml{\isacharunderscore}{\kern0pt}jsig}\ \isavar{sS}\ \isavar{sEq}\ \isavar{sMem}\ \isavar{sAll}\ \isavar{W}\ \isavar{HS}\ \isavar{ent}\ \isavar{cT}\ \isavar{cO}\ \isavar{jsT}\ \isavar{jsO}\ \isavar{jV}\ \isavar{jlT}\ \isavar{jlO}\ \isavar{jiT}\ \isavar{jiO}\ \isavar{ji{\isadigit{2}}O}\ \isavar{gU}{\isacharsemicolon}{\kern0pt}\ \isaconst{gml{\isacharunderscore}{\kern0pt}jsig{\isachardot}{\kern0pt}gml{\isacharunderscore}{\kern0pt}Ty}\ \isavar{sS}\ \isavar{sMem}\ \isavar{W}\ \isavar{ent}\ \isavar{cT}\ \isavar{gU}\ \isavar{gBase}\ \isavar{{\isasymGamma}}\ \isavar{A}{\isasymrbrakk}\ {\isasymLongrightarrow}\ \isaconst{gml{\isacharunderscore}{\kern0pt}jsig{\isachardot}{\kern0pt}gml{\isacharunderscore}{\kern0pt}TyEq}\ \isavar{sS}\ \isavar{sEq}\ \isavar{sMem}\ \isavar{W}\ \isavar{ent}\ \isavar{cT}\ \isavar{gU}\ \isavar{gBase}\ \isavar{{\isasymGamma}}\ \isavar{A}\ \isavar{A}\isasep\isanewline%
}%
\SNIP{Hybrids-Paper-Statements:thm:gml-s-general+1-3}{%
{\isasymlbrakk}\isaconst{gml{\isacharunderscore}{\kern0pt}jsig}\ \isavar{sS}\ \isavar{sEq}\ \isavar{sMem}\ \isavar{sAll}\ \isavar{W}\ \isavar{HS}\ \isavar{ent}\ \isavar{cT}\ \isavar{cO}\ \isavar{jsT}\ \isavar{jsO}\ \isavar{jV}\ \isavar{jlT}\ \isavar{jlO}\ \isavar{jiT}\ \isavar{jiO}\ \isavar{ji{\isadigit{2}}O}\ \isavar{gU}{\isacharsemicolon}{\kern0pt}\ \isaconst{gml{\isacharunderscore}{\kern0pt}jsig{\isachardot}{\kern0pt}gml{\isacharunderscore}{\kern0pt}TyEq}\ \isavar{sS}\ \isavar{sEq}\ \isavar{sMem}\ \isavar{W}\ \isavar{ent}\ \isavar{cT}\ \isavar{gU}\ \isavar{gBase}\ \isavar{{\isasymGamma}}\ \isavar{A}\ \isavar{B}{\isasymrbrakk}\ {\isasymLongrightarrow}\ \isaconst{gml{\isacharunderscore}{\kern0pt}jsig{\isachardot}{\kern0pt}gml{\isacharunderscore}{\kern0pt}TyEq}\ \isavar{sS}\ \isavar{sEq}\ \isavar{sMem}\ \isavar{W}\ \isavar{ent}\ \isavar{cT}\ \isavar{gU}\ \isavar{gBase}\ \isavar{{\isasymGamma}}\ \isavar{B}\ \isavar{A}\isasep\isanewline%
}%
\SNIP{Hybrids-Paper-Statements:thm:gml-s-general+1-4}{%
{\isasymlbrakk}\isaconst{gml{\isacharunderscore}{\kern0pt}jsig}\ \isavar{sS}\ \isavar{sEq}\ \isavar{sMem}\ \isavar{sAll}\ \isavar{W}\ \isavar{HS}\ \isavar{ent}\ \isavar{cT}\ \isavar{cO}\ \isavar{jsT}\ \isavar{jsO}\ \isavar{jV}\ \isavar{jlT}\ \isavar{jlO}\ \isavar{jiT}\ \isavar{jiO}\ \isavar{ji{\isadigit{2}}O}\ \isavar{gU}{\isacharsemicolon}{\kern0pt}\ \isaconst{gml{\isacharunderscore}{\kern0pt}jsig{\isachardot}{\kern0pt}gml{\isacharunderscore}{\kern0pt}TyEq}\ \isavar{sS}\ \isavar{sEq}\ \isavar{sMem}\ \isavar{W}\ \isavar{ent}\ \isavar{cT}\ \isavar{gU}\ \isavar{gBase}\ \isavar{{\isasymGamma}}\ \isavar{A}\ \isavar{B}{\isacharsemicolon}{\kern0pt}\ \isaconst{gml{\isacharunderscore}{\kern0pt}jsig{\isachardot}{\kern0pt}gml{\isacharunderscore}{\kern0pt}TyEq}\ \isavar{sS}\ \isavar{sEq}\ \isavar{sMem}\ \isavar{W}\ \isavar{ent}\ \isavar{cT}\ \isavar{gU}\ \isavar{gBase}\ \isavar{{\isasymGamma}}\ \isavar{B}\ \isavar{C}{\isasymrbrakk}\ {\isasymLongrightarrow}\ \isaconst{gml{\isacharunderscore}{\kern0pt}jsig{\isachardot}{\kern0pt}gml{\isacharunderscore}{\kern0pt}TyEq}\ \isavar{sS}\ \isavar{sEq}\ \isavar{sMem}\ \isavar{W}\ \isavar{ent}\ \isavar{cT}\ \isavar{gU}\ \isavar{gBase}\ \isavar{{\isasymGamma}}\ \isavar{A}\ \isavar{C}\isasep\isanewline%
}%
\SNIP{Hybrids-Paper-Statements:thm:gml-s-general+1-5}{%
{\isasymlbrakk}\isaconst{gml{\isacharunderscore}{\kern0pt}jsig}\ \isavar{sS}\ \isavar{sEq}\ \isavar{sMem}\ \isavar{sAll}\ \isavar{W}\ \isavar{HS}\ \isavar{ent}\ \isavar{cT}\ \isavar{cO}\ \isavar{jsT}\ \isavar{jsO}\ \isavar{jV}\ \isavar{jlT}\ \isavar{jlO}\ \isavar{jiT}\ \isavar{jiO}\ \isavar{ji{\isadigit{2}}O}\ \isavar{gU}{\isacharsemicolon}{\kern0pt}\ \isaconst{gml{\isacharunderscore}{\kern0pt}jsig{\isachardot}{\kern0pt}gml{\isacharunderscore}{\kern0pt}El}\ \isavar{sS}\ \isavar{sMem}\ \isavar{W}\ \isavar{ent}\ \isavar{cT}\ \isavar{cO}\ \isavar{gU}\ \isavar{gBase}\ \isavar{{\isasymGamma}}\ \isavar{a}\ \isavar{A}{\isasymrbrakk}\ {\isasymLongrightarrow}\ \isaconst{gml{\isacharunderscore}{\kern0pt}jsig{\isachardot}{\kern0pt}gml{\isacharunderscore}{\kern0pt}ElEq}\ \isavar{sS}\ \isavar{sEq}\ \isavar{sMem}\ \isavar{W}\ \isavar{ent}\ \isavar{cT}\ \isavar{cO}\ \isavar{gU}\ \isavar{gBase}\ \isavar{{\isasymGamma}}\ \isavar{a}\ \isavar{a}\ \isavar{A}\isasep\isanewline%
}%
\SNIP{Hybrids-Paper-Statements:thm:gml-s-general+1-6}{%
{\isasymlbrakk}\isaconst{gml{\isacharunderscore}{\kern0pt}jsig}\ \isavar{sS}\ \isavar{sEq}\ \isavar{sMem}\ \isavar{sAll}\ \isavar{W}\ \isavar{HS}\ \isavar{ent}\ \isavar{cT}\ \isavar{cO}\ \isavar{jsT}\ \isavar{jsO}\ \isavar{jV}\ \isavar{jlT}\ \isavar{jlO}\ \isavar{jiT}\ \isavar{jiO}\ \isavar{ji{\isadigit{2}}O}\ \isavar{gU}{\isacharsemicolon}{\kern0pt}\ \isaconst{gml{\isacharunderscore}{\kern0pt}jsig{\isachardot}{\kern0pt}gml{\isacharunderscore}{\kern0pt}ElEq}\ \isavar{sS}\ \isavar{sEq}\ \isavar{sMem}\ \isavar{W}\ \isavar{ent}\ \isavar{cT}\ \isavar{cO}\ \isavar{gU}\ \isavar{gBase}\ \isavar{{\isasymGamma}}\ \isavar{a}\ \isavar{b}\ \isavar{A}{\isasymrbrakk}\ {\isasymLongrightarrow}\ \isaconst{gml{\isacharunderscore}{\kern0pt}jsig{\isachardot}{\kern0pt}gml{\isacharunderscore}{\kern0pt}ElEq}\ \isavar{sS}\ \isavar{sEq}\ \isavar{sMem}\ \isavar{W}\ \isavar{ent}\ \isavar{cT}\ \isavar{cO}\ \isavar{gU}\ \isavar{gBase}\ \isavar{{\isasymGamma}}\ \isavar{b}\ \isavar{a}\ \isavar{A}\isasep\isanewline%
}%
\SNIP{Hybrids-Paper-Statements:thm:gml-s-general+1-7}{%
{\isasymlbrakk}\isaconst{gml{\isacharunderscore}{\kern0pt}jsig}\ \isavar{sS}\ \isavar{sEq}\ \isavar{sMem}\ \isavar{sAll}\ \isavar{W}\ \isavar{HS}\ \isavar{ent}\ \isavar{cT}\ \isavar{cO}\ \isavar{jsT}\ \isavar{jsO}\ \isavar{jV}\ \isavar{jlT}\ \isavar{jlO}\ \isavar{jiT}\ \isavar{jiO}\ \isavar{ji{\isadigit{2}}O}\ \isavar{gU}{\isacharsemicolon}{\kern0pt}\ \isaconst{gml{\isacharunderscore}{\kern0pt}jsig{\isachardot}{\kern0pt}gml{\isacharunderscore}{\kern0pt}ElEq}\ \isavar{sS}\ \isavar{sEq}\ \isavar{sMem}\ \isavar{W}\ \isavar{ent}\ \isavar{cT}\ \isavar{cO}\ \isavar{gU}\ \isavar{gBase}\ \isavar{{\isasymGamma}}\ \isavar{a}\ \isavar{b}\ \isavar{A}{\isacharsemicolon}{\kern0pt}\ \isaconst{gml{\isacharunderscore}{\kern0pt}jsig{\isachardot}{\kern0pt}gml{\isacharunderscore}{\kern0pt}ElEq}\ \isavar{sS}\ \isavar{sEq}\ \isavar{sMem}\ \isavar{W}\ \isavar{ent}\ \isavar{cT}\ \isavar{cO}\ \isavar{gU}\ \isavar{gBase}\ \isavar{{\isasymGamma}}\ \isavar{b}\ \isavar{c}\ \isavar{A}{\isasymrbrakk}\ {\isasymLongrightarrow}\ \isaconst{gml{\isacharunderscore}{\kern0pt}jsig{\isachardot}{\kern0pt}gml{\isacharunderscore}{\kern0pt}ElEq}\ \isavar{sS}\ \isavar{sEq}\ \isavar{sMem}\ \isavar{W}\ \isavar{ent}\ \isavar{cT}\ \isavar{cO}\ \isavar{gU}\ \isavar{gBase}\ \isavar{{\isasymGamma}}\ \isavar{a}\ \isavar{c}\ \isavar{A}\isasep\isanewline%
}%
\SNIP{Hybrids-Paper-Statements:thm:gml-s-general+1-8}{%
{\isasymlbrakk}\isaconst{gml{\isacharunderscore}{\kern0pt}jsig}\ \isavar{sS}\ \isavar{sEq}\ \isavar{sMem}\ \isavar{sAll}\ \isavar{W}\ \isavar{HS}\ \isavar{ent}\ \isavar{cT}\ \isavar{cO}\ \isavar{jsT}\ \isavar{jsO}\ \isavar{jV}\ \isavar{jlT}\ \isavar{jlO}\ \isavar{jiT}\ \isavar{jiO}\ \isavar{ji{\isadigit{2}}O}\ \isavar{gU}{\isacharsemicolon}{\kern0pt}\ \isaconst{gml{\isacharunderscore}{\kern0pt}jsig{\isachardot}{\kern0pt}gml{\isacharunderscore}{\kern0pt}El}\ \isavar{sS}\ \isavar{sMem}\ \isavar{W}\ \isavar{ent}\ \isavar{cT}\ \isavar{cO}\ \isavar{gU}\ \isavar{gBase}\ \isavar{{\isasymGamma}}\ \isavar{a}\ \isavar{A}{\isacharsemicolon}{\kern0pt}\ \isaconst{gml{\isacharunderscore}{\kern0pt}jsig{\isachardot}{\kern0pt}gml{\isacharunderscore}{\kern0pt}TyEq}\ \isavar{sS}\ \isavar{sEq}\ \isavar{sMem}\ \isavar{W}\ \isavar{ent}\ \isavar{cT}\ \isavar{gU}\ \isavar{gBase}\ \isavar{{\isasymGamma}}\ \isavar{A}\ \isavar{B}{\isasymrbrakk}\ {\isasymLongrightarrow}\ \isaconst{gml{\isacharunderscore}{\kern0pt}jsig{\isachardot}{\kern0pt}gml{\isacharunderscore}{\kern0pt}El}\ \isavar{sS}\ \isavar{sMem}\ \isavar{W}\ \isavar{ent}\ \isavar{cT}\ \isavar{cO}\ \isavar{gU}\ \isavar{gBase}\ \isavar{{\isasymGamma}}\ \isavar{a}\ \isavar{B}\isasep\isanewline%
}%
\SNIP{Hybrids-Paper-Statements:thm:gml-s-general+1-9}{%
{\isasymlbrakk}\isaconst{gml{\isacharunderscore}{\kern0pt}jsig}\ \isavar{sS}\ \isavar{sEq}\ \isavar{sMem}\ \isavar{sAll}\ \isavar{W}\ \isavar{HS}\ \isavar{ent}\ \isavar{cT}\ \isavar{cO}\ \isavar{jsT}\ \isavar{jsO}\ \isavar{jV}\ \isavar{jlT}\ \isavar{jlO}\ \isavar{jiT}\ \isavar{jiO}\ \isavar{ji{\isadigit{2}}O}\ \isavar{gU}{\isacharsemicolon}{\kern0pt}\ \isaconst{gml{\isacharunderscore}{\kern0pt}jsig{\isachardot}{\kern0pt}gml{\isacharunderscore}{\kern0pt}ElEq}\ \isavar{sS}\ \isavar{sEq}\ \isavar{sMem}\ \isavar{W}\ \isavar{ent}\ \isavar{cT}\ \isavar{cO}\ \isavar{gU}\ \isavar{gBase}\ \isavar{{\isasymGamma}}\ \isavar{a}\ \isavar{b}\ \isavar{A}{\isacharsemicolon}{\kern0pt}\ \isaconst{gml{\isacharunderscore}{\kern0pt}jsig{\isachardot}{\kern0pt}gml{\isacharunderscore}{\kern0pt}TyEq}\ \isavar{sS}\ \isavar{sEq}\ \isavar{sMem}\ \isavar{W}\ \isavar{ent}\ \isavar{cT}\ \isavar{gU}\ \isavar{gBase}\ \isavar{{\isasymGamma}}\ \isavar{A}\ \isavar{B}{\isasymrbrakk}\ {\isasymLongrightarrow}\ \isaconst{gml{\isacharunderscore}{\kern0pt}jsig{\isachardot}{\kern0pt}gml{\isacharunderscore}{\kern0pt}ElEq}\ \isavar{sS}\ \isavar{sEq}\ \isavar{sMem}\ \isavar{W}\ \isavar{ent}\ \isavar{cT}\ \isavar{cO}\ \isavar{gU}\ \isavar{gBase}\ \isavar{{\isasymGamma}}\ \isavar{a}\ \isavar{b}\ \isavar{B}\isasep\isanewline%
}%
\SNIP{Hybrids-Paper-Statements:thm:gml-s-general+1-10}{%
\isaconst{gml{\isacharunderscore}{\kern0pt}jsig}\ \isavar{sS}\ \isavar{sEq}\ \isavar{sMem}\ \isavar{sAll}\ \isavar{W}\ \isavar{HS}\ \isavar{ent}\ \isavar{cT}\ \isavar{cO}\ \isavar{jsT}\ \isavar{jsO}\ \isavar{jV}\ \isavar{jlT}\ \isavar{jlO}\ \isavar{jiT}\ \isavar{jiO}\ \isavar{ji{\isadigit{2}}O}\ \isavar{gU}\ {\isasymLongrightarrow}\ \isaconst{gml{\isacharunderscore}{\kern0pt}jsig{\isachardot}{\kern0pt}gml{\isacharunderscore}{\kern0pt}Mor}\ \isavar{sS}\ \isavar{sMem}\ \isavar{W}\ \isavar{ent}\ \isavar{cT}\ \isavar{cO}\ \isavar{gU}\ \isavar{gBase}\ \isavar{{\isasymDelta}}\ \isavar{{\isasymsigma}}\ {\isacharbrackleft}{\kern0pt}{\isacharbrackright}{\kern0pt}\isasep\isanewline%
}%
\SNIP{Hybrids-Paper-Statements:thm:gml-s-general+1-11}{%
\isaconst{gml{\isacharunderscore}{\kern0pt}jsig}\ \isavar{sS}\ \isavar{sEq}\ \isavar{sMem}\ \isavar{sAll}\ \isavar{W}\ \isavar{HS}\ \isavar{ent}\ \isavar{cT}\ \isavar{cO}\ \isavar{jsT}\ \isavar{jsO}\ \isavar{jV}\ \isavar{jlT}\ \isavar{jlO}\ \isavar{jiT}\ \isavar{jiO}\ \isavar{ji{\isadigit{2}}O}\ \isavar{gU}\ {\isasymLongrightarrow}\ \isaconst{gml{\isacharunderscore}{\kern0pt}jsig{\isachardot}{\kern0pt}gml{\isacharunderscore}{\kern0pt}Mor}\ \isavar{sS}\ \isavar{sMem}\ \isavar{W}\ \isavar{ent}\ \isavar{cT}\ \isavar{cO}\ \isavar{gU}\ \isavar{gBase}\ \isavar{{\isasymGamma}}\ \isavar{jV}\ \isavar{{\isasymGamma}}\isasep\isanewline%
}%
\SNIP{Hybrids-Paper-Statements:thm:gml-s-general+1-12}{%
{\isasymlbrakk}\isaconst{gml{\isacharunderscore}{\kern0pt}jsig}\ \isavar{sS}\ \isavar{sEq}\ \isavar{sMem}\ \isavar{sAll}\ \isavar{W}\ \isavar{HS}\ \isavar{ent}\ \isavar{cT}\ \isavar{cO}\ \isavar{jsT}\ \isavar{jsO}\ \isavar{jV}\ \isavar{jlT}\ \isavar{jlO}\ \isavar{jiT}\ \isavar{jiO}\ \isavar{ji{\isadigit{2}}O}\ \isavar{gU}{\isacharsemicolon}{\kern0pt}\ \isaconst{gml{\isacharunderscore}{\kern0pt}jsig{\isachardot}{\kern0pt}gml{\isacharunderscore}{\kern0pt}Ty}\ \isavar{sS}\ \isavar{sMem}\ \isavar{W}\ \isavar{ent}\ \isavar{cT}\ \isavar{gU}\ \isavar{gBase}\ \isavar{{\isasymDelta}}\ \isavar{B}{\isasymrbrakk}\ {\isasymLongrightarrow}\ \isaconst{gml{\isacharunderscore}{\kern0pt}jsig{\isachardot}{\kern0pt}gml{\isacharunderscore}{\kern0pt}Mor}\ \isavar{sS}\ \isavar{sMem}\ \isavar{W}\ \isavar{ent}\ \isavar{cT}\ \isavar{cO}\ \isavar{gU}\ \isavar{gBase}\ {\isacharparenleft}{\kern0pt}\isavar{B}\ {\isacharhash}{\kern0pt}\ \isavar{{\isasymDelta}}{\isacharparenright}{\kern0pt}\ {\isacharparenleft}{\kern0pt}{\isasymlambda}\isabound{i}{\isachardot}{\kern0pt}\ \isavar{jV}\ {\isacharparenleft}{\kern0pt}\isaconst{Suc}\ \isabound{i}{\isacharparenright}{\kern0pt}{\isacharparenright}{\kern0pt}\ \isavar{{\isasymDelta}}\isasep\isanewline%
}%
\SNIP{Hybrids-Paper-Statements:thm:gml-s-general+1-13}{%
{\isasymlbrakk}\isaconst{gml{\isacharunderscore}{\kern0pt}jsig}\ \isavar{sS}\ \isavar{sEq}\ \isavar{sMem}\ \isavar{sAll}\ \isavar{W}\ \isavar{HS}\ \isavar{ent}\ \isavar{cT}\ \isavar{cO}\ \isavar{jsT}\ \isavar{jsO}\ \isavar{jV}\ \isavar{jlT}\ \isavar{jlO}\ \isavar{jiT}\ \isavar{jiO}\ \isavar{ji{\isadigit{2}}O}\ \isavar{gU}{\isacharsemicolon}{\kern0pt}\ \isaconst{gml{\isacharunderscore}{\kern0pt}jsig{\isachardot}{\kern0pt}gml{\isacharunderscore}{\kern0pt}Mor}\ \isavar{sS}\ \isavar{sMem}\ \isavar{W}\ \isavar{ent}\ \isavar{cT}\ \isavar{cO}\ \isavar{gU}\ \isavar{gBase}\ \isavar{{\isasymDelta}}\ \isavar{{\isasymsigma}}\ \isavar{{\isasymGamma}}{\isacharsemicolon}{\kern0pt}\ \isaconst{gml{\isacharunderscore}{\kern0pt}jsig{\isachardot}{\kern0pt}gml{\isacharunderscore}{\kern0pt}El}\ \isavar{sS}\ \isavar{sMem}\ \isavar{W}\ \isavar{ent}\ \isavar{cT}\ \isavar{cO}\ \isavar{gU}\ \isavar{gBase}\ \isavar{{\isasymDelta}}\ \isavar{a}\ {\isacharparenleft}{\kern0pt}\isavar{jsT}\ \isavar{{\isasymsigma}}\ \isavar{A}{\isacharparenright}{\kern0pt}{\isasymrbrakk}\ {\isasymLongrightarrow}\ \isaconst{gml{\isacharunderscore}{\kern0pt}jsig{\isachardot}{\kern0pt}gml{\isacharunderscore}{\kern0pt}Mor}\ \isavar{sS}\ \isavar{sMem}\ \isavar{W}\ \isavar{ent}\ \isavar{cT}\ \isavar{cO}\ \isavar{gU}\ \isavar{gBase}\ \isavar{{\isasymDelta}}\ {\isacharparenleft}{\kern0pt}\isaconst{case{\isacharunderscore}{\kern0pt}nat}\ \isavar{a}\ \isavar{{\isasymsigma}}{\isacharparenright}{\kern0pt}\ {\isacharparenleft}{\kern0pt}\isavar{A}\ {\isacharhash}{\kern0pt}\ \isavar{{\isasymGamma}}{\isacharparenright}{\kern0pt}\isasep\isanewline%
}%
\SNIP{Hybrids-Paper-Statements:thm:gml-s-general+1-14}{%
{\isasymlbrakk}\isaconst{gml{\isacharunderscore}{\kern0pt}jsig}\ \isavar{sS}\ \isavar{sEq}\ \isavar{sMem}\ \isavar{sAll}\ \isavar{W}\ \isavar{HS}\ \isavar{ent}\ \isavar{cT}\ \isavar{cO}\ \isavar{jsT}\ \isavar{jsO}\ \isavar{jV}\ \isavar{jlT}\ \isavar{jlO}\ \isavar{jiT}\ \isavar{jiO}\ \isavar{ji{\isadigit{2}}O}\ \isavar{gU}{\isacharsemicolon}{\kern0pt}\ \isaconst{gml{\isacharunderscore}{\kern0pt}jsig{\isachardot}{\kern0pt}gml{\isacharunderscore}{\kern0pt}Mor}\ \isavar{sS}\ \isavar{sMem}\ \isavar{W}\ \isavar{ent}\ \isavar{cT}\ \isavar{cO}\ \isavar{gU}\ \isavar{gBase}\ \isavar{{\isasymDelta}}\ \isavar{{\isasymsigma}}\ \isavar{{\isasymGamma}}{\isacharsemicolon}{\kern0pt}\ \isaconst{gml{\isacharunderscore}{\kern0pt}jsig{\isachardot}{\kern0pt}gml{\isacharunderscore}{\kern0pt}Mor}\ \isavar{sS}\ \isavar{sMem}\ \isavar{W}\ \isavar{ent}\ \isavar{cT}\ \isavar{cO}\ \isavar{gU}\ \isavar{gBase}\ \isavar{{\isasymTheta}}\ \isavar{{\isasymrho}}\ \isavar{{\isasymDelta}}{\isasymrbrakk}\ {\isasymLongrightarrow}\ \isaconst{gml{\isacharunderscore}{\kern0pt}jsig{\isachardot}{\kern0pt}gml{\isacharunderscore}{\kern0pt}Mor}\ \isavar{sS}\ \isavar{sMem}\ \isavar{W}\ \isavar{ent}\ \isavar{cT}\ \isavar{cO}\ \isavar{gU}\ \isavar{gBase}\ \isavar{{\isasymTheta}}\ {\isacharparenleft}{\kern0pt}{\isasymlambda}\isabound{i}{\isachardot}{\kern0pt}\ \isavar{jsO}\ \isavar{{\isasymrho}}\ {\isacharparenleft}{\kern0pt}\isavar{{\isasymsigma}}\ \isabound{i}{\isacharparenright}{\kern0pt}{\isacharparenright}{\kern0pt}\ \isavar{{\isasymGamma}}\isasep\isanewline%
}%
\SNIP{Hybrids-Paper-Statements:thm:gml-s-general+1-15}{%
{\isasymlbrakk}\isaconst{gml{\isacharunderscore}{\kern0pt}jsig}\ \isavar{sS}\ \isavar{sEq}\ \isavar{sMem}\ \isavar{sAll}\ \isavar{W}\ \isavar{HS}\ \isavar{ent}\ \isavar{cT}\ \isavar{cO}\ \isavar{jsT}\ \isavar{jsO}\ \isavar{jV}\ \isavar{jlT}\ \isavar{jlO}\ \isavar{jiT}\ \isavar{jiO}\ \isavar{ji{\isadigit{2}}O}\ \isavar{gU}{\isacharsemicolon}{\kern0pt}\ \isaconst{gml{\isacharunderscore}{\kern0pt}jsig{\isachardot}{\kern0pt}gml{\isacharunderscore}{\kern0pt}Ty}\ \isavar{sS}\ \isavar{sMem}\ \isavar{W}\ \isavar{ent}\ \isavar{cT}\ \isavar{gU}\ \isavar{gBase}\ \isavar{{\isasymGamma}}\ \isavar{A}{\isacharsemicolon}{\kern0pt}\ \isaconst{gml{\isacharunderscore}{\kern0pt}jsig{\isachardot}{\kern0pt}gml{\isacharunderscore}{\kern0pt}Mor}\ \isavar{sS}\ \isavar{sMem}\ \isavar{W}\ \isavar{ent}\ \isavar{cT}\ \isavar{cO}\ \isavar{gU}\ \isavar{gBase}\ \isavar{{\isasymDelta}}\ \isavar{{\isasymsigma}}\ \isavar{{\isasymGamma}}{\isasymrbrakk}\ {\isasymLongrightarrow}\ \isaconst{gml{\isacharunderscore}{\kern0pt}jsig{\isachardot}{\kern0pt}gml{\isacharunderscore}{\kern0pt}Ty}\ \isavar{sS}\ \isavar{sMem}\ \isavar{W}\ \isavar{ent}\ \isavar{cT}\ \isavar{gU}\ \isavar{gBase}\ \isavar{{\isasymDelta}}\ {\isacharparenleft}{\kern0pt}\isavar{jsT}\ \isavar{{\isasymsigma}}\ \isavar{A}{\isacharparenright}{\kern0pt}\isasep\isanewline%
}%
\SNIP{Hybrids-Paper-Statements:thm:gml-s-general+1-16}{%
{\isasymlbrakk}\isaconst{gml{\isacharunderscore}{\kern0pt}jsig}\ \isavar{sS}\ \isavar{sEq}\ \isavar{sMem}\ \isavar{sAll}\ \isavar{W}\ \isavar{HS}\ \isavar{ent}\ \isavar{cT}\ \isavar{cO}\ \isavar{jsT}\ \isavar{jsO}\ \isavar{jV}\ \isavar{jlT}\ \isavar{jlO}\ \isavar{jiT}\ \isavar{jiO}\ \isavar{ji{\isadigit{2}}O}\ \isavar{gU}{\isacharsemicolon}{\kern0pt}\ \isaconst{gml{\isacharunderscore}{\kern0pt}jsig{\isachardot}{\kern0pt}gml{\isacharunderscore}{\kern0pt}TyEq}\ \isavar{sS}\ \isavar{sEq}\ \isavar{sMem}\ \isavar{W}\ \isavar{ent}\ \isavar{cT}\ \isavar{gU}\ \isavar{gBase}\ \isavar{{\isasymGamma}}\ \isavar{A}\ \isavar{B}{\isacharsemicolon}{\kern0pt}\ \isaconst{gml{\isacharunderscore}{\kern0pt}jsig{\isachardot}{\kern0pt}gml{\isacharunderscore}{\kern0pt}Mor}\ \isavar{sS}\ \isavar{sMem}\ \isavar{W}\ \isavar{ent}\ \isavar{cT}\ \isavar{cO}\ \isavar{gU}\ \isavar{gBase}\ \isavar{{\isasymDelta}}\ \isavar{{\isasymsigma}}\ \isavar{{\isasymGamma}}{\isasymrbrakk}\ {\isasymLongrightarrow}\ \isaconst{gml{\isacharunderscore}{\kern0pt}jsig{\isachardot}{\kern0pt}gml{\isacharunderscore}{\kern0pt}TyEq}\ \isavar{sS}\ \isavar{sEq}\ \isavar{sMem}\ \isavar{W}\ \isavar{ent}\ \isavar{cT}\ \isavar{gU}\ \isavar{gBase}\ \isavar{{\isasymDelta}}\ {\isacharparenleft}{\kern0pt}\isavar{jsT}\ \isavar{{\isasymsigma}}\ \isavar{A}{\isacharparenright}{\kern0pt}\ {\isacharparenleft}{\kern0pt}\isavar{jsT}\ \isavar{{\isasymsigma}}\ \isavar{B}{\isacharparenright}{\kern0pt}\isasep\isanewline%
}%
\SNIP{Hybrids-Paper-Statements:thm:gml-s-general+1-17}{%
{\isasymlbrakk}\isaconst{gml{\isacharunderscore}{\kern0pt}jsig}\ \isavar{sS}\ \isavar{sEq}\ \isavar{sMem}\ \isavar{sAll}\ \isavar{W}\ \isavar{HS}\ \isavar{ent}\ \isavar{cT}\ \isavar{cO}\ \isavar{jsT}\ \isavar{jsO}\ \isavar{jV}\ \isavar{jlT}\ \isavar{jlO}\ \isavar{jiT}\ \isavar{jiO}\ \isavar{ji{\isadigit{2}}O}\ \isavar{gU}{\isacharsemicolon}{\kern0pt}\ \isaconst{gml{\isacharunderscore}{\kern0pt}jsig{\isachardot}{\kern0pt}gml{\isacharunderscore}{\kern0pt}El}\ \isavar{sS}\ \isavar{sMem}\ \isavar{W}\ \isavar{ent}\ \isavar{cT}\ \isavar{cO}\ \isavar{gU}\ \isavar{gBase}\ \isavar{{\isasymGamma}}\ \isavar{a}\ \isavar{A}{\isacharsemicolon}{\kern0pt}\ \isaconst{gml{\isacharunderscore}{\kern0pt}jsig{\isachardot}{\kern0pt}gml{\isacharunderscore}{\kern0pt}Mor}\ \isavar{sS}\ \isavar{sMem}\ \isavar{W}\ \isavar{ent}\ \isavar{cT}\ \isavar{cO}\ \isavar{gU}\ \isavar{gBase}\ \isavar{{\isasymDelta}}\ \isavar{{\isasymsigma}}\ \isavar{{\isasymGamma}}{\isasymrbrakk}\ {\isasymLongrightarrow}\ \isaconst{gml{\isacharunderscore}{\kern0pt}jsig{\isachardot}{\kern0pt}gml{\isacharunderscore}{\kern0pt}El}\ \isavar{sS}\ \isavar{sMem}\ \isavar{W}\ \isavar{ent}\ \isavar{cT}\ \isavar{cO}\ \isavar{gU}\ \isavar{gBase}\ \isavar{{\isasymDelta}}\ {\isacharparenleft}{\kern0pt}\isavar{jsO}\ \isavar{{\isasymsigma}}\ \isavar{a}{\isacharparenright}{\kern0pt}\ {\isacharparenleft}{\kern0pt}\isavar{jsT}\ \isavar{{\isasymsigma}}\ \isavar{A}{\isacharparenright}{\kern0pt}\isasep\isanewline%
}%
\SNIP{Hybrids-Paper-Statements:thm:gml-s-general+1-18}{%
{\isasymlbrakk}\isaconst{gml{\isacharunderscore}{\kern0pt}jsig}\ \isavar{sS}\ \isavar{sEq}\ \isavar{sMem}\ \isavar{sAll}\ \isavar{W}\ \isavar{HS}\ \isavar{ent}\ \isavar{cT}\ \isavar{cO}\ \isavar{jsT}\ \isavar{jsO}\ \isavar{jV}\ \isavar{jlT}\ \isavar{jlO}\ \isavar{jiT}\ \isavar{jiO}\ \isavar{ji{\isadigit{2}}O}\ \isavar{gU}{\isacharsemicolon}{\kern0pt}\ \isaconst{gml{\isacharunderscore}{\kern0pt}jsig{\isachardot}{\kern0pt}gml{\isacharunderscore}{\kern0pt}ElEq}\ \isavar{sS}\ \isavar{sEq}\ \isavar{sMem}\ \isavar{W}\ \isavar{ent}\ \isavar{cT}\ \isavar{cO}\ \isavar{gU}\ \isavar{gBase}\ \isavar{{\isasymGamma}}\ \isavar{a}\ \isavar{b}\ \isavar{A}{\isacharsemicolon}{\kern0pt}\ \isaconst{gml{\isacharunderscore}{\kern0pt}jsig{\isachardot}{\kern0pt}gml{\isacharunderscore}{\kern0pt}Mor}\ \isavar{sS}\ \isavar{sMem}\ \isavar{W}\ \isavar{ent}\ \isavar{cT}\ \isavar{cO}\ \isavar{gU}\ \isavar{gBase}\ \isavar{{\isasymDelta}}\ \isavar{{\isasymsigma}}\ \isavar{{\isasymGamma}}{\isasymrbrakk}\ {\isasymLongrightarrow}\ \isaconst{gml{\isacharunderscore}{\kern0pt}jsig{\isachardot}{\kern0pt}gml{\isacharunderscore}{\kern0pt}ElEq}\ \isavar{sS}\ \isavar{sEq}\ \isavar{sMem}\ \isavar{W}\ \isavar{ent}\ \isavar{cT}\ \isavar{cO}\ \isavar{gU}\ \isavar{gBase}\ \isavar{{\isasymDelta}}\ {\isacharparenleft}{\kern0pt}\isavar{jsO}\ \isavar{{\isasymsigma}}\ \isavar{a}{\isacharparenright}{\kern0pt}\ {\isacharparenleft}{\kern0pt}\isavar{jsO}\ \isavar{{\isasymsigma}}\ \isavar{b}{\isacharparenright}{\kern0pt}\ {\isacharparenleft}{\kern0pt}\isavar{jsT}\ \isavar{{\isasymsigma}}\ \isavar{A}{\isacharparenright}{\kern0pt}\isasep\isanewline%
}%
\SNIP{Hybrids-Paper-Statements:thm:gml-s-general+1-19}{%
{\isasymlbrakk}\isaconst{gml{\isacharunderscore}{\kern0pt}jsig}\ \isavar{sS}\ \isavar{sEq}\ \isavar{sMem}\ \isavar{sAll}\ \isavar{W}\ \isavar{HS}\ \isavar{ent}\ \isavar{cT}\ \isavar{cO}\ \isavar{jsT}\ \isavar{jsO}\ \isavar{jV}\ \isavar{jlT}\ \isavar{jlO}\ \isavar{jiT}\ \isavar{jiO}\ \isavar{ji{\isadigit{2}}O}\ \isavar{gU}{\isacharsemicolon}{\kern0pt}\ \isaconst{gml{\isacharunderscore}{\kern0pt}jsig{\isachardot}{\kern0pt}gml{\isacharunderscore}{\kern0pt}ElEq}\ \isavar{sS}\ \isavar{sEq}\ \isavar{sMem}\ \isavar{W}\ \isavar{ent}\ \isavar{cT}\ \isavar{cO}\ \isavar{gU}\ \isavar{gBase}\ \isavar{{\isasymGamma}}\ \isavar{a}\ \isavar{a{\isacharprime}{\kern0pt}}\ \isavar{A}{\isacharsemicolon}{\kern0pt}\ \isaconst{gml{\isacharunderscore}{\kern0pt}jsig{\isachardot}{\kern0pt}gml{\isacharunderscore}{\kern0pt}Ty}\ \isavar{sS}\ \isavar{sMem}\ \isavar{W}\ \isavar{ent}\ \isavar{cT}\ \isavar{gU}\ \isavar{gBase}\ {\isacharparenleft}{\kern0pt}\isavar{A}\ {\isacharhash}{\kern0pt}\ \isavar{{\isasymGamma}}{\isacharparenright}{\kern0pt}\ \isavar{B}{\isasymrbrakk}\ {\isasymLongrightarrow}\ \isaconst{gml{\isacharunderscore}{\kern0pt}jsig{\isachardot}{\kern0pt}gml{\isacharunderscore}{\kern0pt}TyEq}\ \isavar{sS}\ \isavar{sEq}\ \isavar{sMem}\ \isavar{W}\ \isavar{ent}\ \isavar{cT}\ \isavar{gU}\ \isavar{gBase}\ \isavar{{\isasymGamma}}\ {\isacharparenleft}{\kern0pt}\isavar{jiT}\ \isavar{a}\ \isavar{B}{\isacharparenright}{\kern0pt}\ {\isacharparenleft}{\kern0pt}\isavar{jiT}\ \isavar{a{\isacharprime}{\kern0pt}}\ \isavar{B}{\isacharparenright}{\kern0pt}\isasep\isanewline%
}%
\SNIP{Hybrids-Paper-Statements:thm:gml-s-general+1-20}{%
{\isasymlbrakk}\isaconst{gml{\isacharunderscore}{\kern0pt}jsig}\ \isavar{sS}\ \isavar{sEq}\ \isavar{sMem}\ \isavar{sAll}\ \isavar{W}\ \isavar{HS}\ \isavar{ent}\ \isavar{cT}\ \isavar{cO}\ \isavar{jsT}\ \isavar{jsO}\ \isavar{jV}\ \isavar{jlT}\ \isavar{jlO}\ \isavar{jiT}\ \isavar{jiO}\ \isavar{ji{\isadigit{2}}O}\ \isavar{gU}{\isacharsemicolon}{\kern0pt}\ \isaconst{gml{\isacharunderscore}{\kern0pt}jsig{\isachardot}{\kern0pt}gml{\isacharunderscore}{\kern0pt}ElEq}\ \isavar{sS}\ \isavar{sEq}\ \isavar{sMem}\ \isavar{W}\ \isavar{ent}\ \isavar{cT}\ \isavar{cO}\ \isavar{gU}\ \isavar{gBase}\ \isavar{{\isasymGamma}}\ \isavar{a}\ \isavar{a{\isacharprime}{\kern0pt}}\ \isavar{A}{\isacharsemicolon}{\kern0pt}\ \isaconst{gml{\isacharunderscore}{\kern0pt}jsig{\isachardot}{\kern0pt}gml{\isacharunderscore}{\kern0pt}El}\ \isavar{sS}\ \isavar{sMem}\ \isavar{W}\ \isavar{ent}\ \isavar{cT}\ \isavar{cO}\ \isavar{gU}\ \isavar{gBase}\ {\isacharparenleft}{\kern0pt}\isavar{A}\ {\isacharhash}{\kern0pt}\ \isavar{{\isasymGamma}}{\isacharparenright}{\kern0pt}\ \isavar{b}\ \isavar{B}{\isasymrbrakk}\ {\isasymLongrightarrow}\ \isaconst{gml{\isacharunderscore}{\kern0pt}jsig{\isachardot}{\kern0pt}gml{\isacharunderscore}{\kern0pt}ElEq}\ \isavar{sS}\ \isavar{sEq}\ \isavar{sMem}\ \isavar{W}\ \isavar{ent}\ \isavar{cT}\ \isavar{cO}\ \isavar{gU}\ \isavar{gBase}\ \isavar{{\isasymGamma}}\ {\isacharparenleft}{\kern0pt}\isavar{jiO}\ \isavar{a}\ \isavar{b}{\isacharparenright}{\kern0pt}\ {\isacharparenleft}{\kern0pt}\isavar{jiO}\ \isavar{a{\isacharprime}{\kern0pt}}\ \isavar{b}{\isacharparenright}{\kern0pt}\ {\isacharparenleft}{\kern0pt}\isavar{jiT}\ \isavar{a}\ \isavar{B}{\isacharparenright}{\kern0pt}\isasep\isanewline%
}%
\SNIP{Hybrids-Paper-Statements:thm:gml-s-general+1-21}{%
{\isasymlbrakk}\isaconst{gml{\isacharunderscore}{\kern0pt}jsig}\ \isavar{sS}\ \isavar{sEq}\ \isavar{sMem}\ \isavar{sAll}\ \isavar{W}\ \isavar{HS}\ \isavar{ent}\ \isavar{cT}\ \isavar{cO}\ \isavar{jsT}\ \isavar{jsO}\ \isavar{jV}\ \isavar{jlT}\ \isavar{jlO}\ \isavar{jiT}\ \isavar{jiO}\ \isavar{ji{\isadigit{2}}O}\ \isavar{gU}{\isacharsemicolon}{\kern0pt}\ \isaconst{gml{\isacharunderscore}{\kern0pt}jsig{\isachardot}{\kern0pt}gml{\isacharunderscore}{\kern0pt}Ty}\ \isavar{sS}\ \isavar{sMem}\ \isavar{W}\ \isavar{ent}\ \isavar{cT}\ \isavar{gU}\ \isavar{gBase}\ \isavar{{\isasymGamma}}\ \isavar{B}{\isacharsemicolon}{\kern0pt}\ \isavar{k}\ {\isasymle}\ \isaconst{length}\ \isavar{{\isasymGamma}}{\isacharsemicolon}{\kern0pt}\ \isaconst{gml{\isacharunderscore}{\kern0pt}jsig{\isachardot}{\kern0pt}gml{\isacharunderscore}{\kern0pt}Mor}\ \isavar{sS}\ \isavar{sMem}\ \isavar{W}\ \isavar{ent}\ \isavar{cT}\ \isavar{cO}\ \isavar{gU}\ \isavar{gBase}\ \isavar{{\isasymDelta}}\ {\isacharparenleft}{\kern0pt}{\isasymlambda}\isabound{i}{\isachardot}{\kern0pt}\ \isavar{{\isasymsigma}}\ {\isacharparenleft}{\kern0pt}\isavar{k}\ {\isacharplus}{\kern0pt}\ \isabound{i}{\isacharparenright}{\kern0pt}{\isacharparenright}{\kern0pt}\ {\isacharparenleft}{\kern0pt}\isaconst{drop}\ \isavar{k}\ \isavar{{\isasymGamma}}{\isacharparenright}{\kern0pt}{\isacharsemicolon}{\kern0pt}\ {\isasymAnd}\isabound{i}{\isachardot}{\kern0pt}\ \isaconst{Suc}\ \isabound{i}\ {\isacharless}{\kern0pt}\ \isavar{k}\ {\isasymLongrightarrow}\ \isaconst{gml{\isacharunderscore}{\kern0pt}jsig{\isachardot}{\kern0pt}gml{\isacharunderscore}{\kern0pt}Ty}\ \isavar{sS}\ \isavar{sMem}\ \isavar{W}\ \isavar{ent}\ \isavar{cT}\ \isavar{gU}\ \isavar{gBase}\ {\isacharparenleft}{\kern0pt}\isaconst{drop}\ {\isacharparenleft}{\kern0pt}\isaconst{Suc}\ \isabound{i}{\isacharparenright}{\kern0pt}\ \isavar{{\isasymGamma}}{\isacharparenright}{\kern0pt}\ {\isacharparenleft}{\kern0pt}\isavar{{\isasymGamma}}\ {\isacharbang}{\kern0pt}\ \isabound{i}{\isacharparenright}{\kern0pt}{\isacharsemicolon}{\kern0pt}\ {\isasymAnd}\isabound{i}{\isachardot}{\kern0pt}\ \isabound{i}\ {\isacharless}{\kern0pt}\ \isavar{k}\ {\isasymLongrightarrow}\ \isaconst{gml{\isacharunderscore}{\kern0pt}jsig{\isachardot}{\kern0pt}gml{\isacharunderscore}{\kern0pt}ElEq}\ \isavar{sS}\ \isavar{sEq}\ \isavar{sMem}\ \isavar{W}\ \isavar{ent}\ \isavar{cT}\ \isavar{cO}\ \isavar{gU}\ \isavar{gBase}\ \isavar{{\isasymDelta}}\ {\isacharparenleft}{\kern0pt}\isavar{{\isasymsigma}}\ \isabound{i}{\isacharparenright}{\kern0pt}\ {\isacharparenleft}{\kern0pt}\isavar{{\isasymsigma}{\isacharprime}{\kern0pt}}\ \isabound{i}{\isacharparenright}{\kern0pt}\ {\isacharparenleft}{\kern0pt}\isavar{jsT}\ {\isacharparenleft}{\kern0pt}{\isasymlambda}\isabound{j}{\isachardot}{\kern0pt}\ \isavar{{\isasymsigma}}\ {\isacharparenleft}{\kern0pt}\isaconst{Suc}\ {\isacharparenleft}{\kern0pt}\isabound{i}\ {\isacharplus}{\kern0pt}\ \isabound{j}{\isacharparenright}{\kern0pt}{\isacharparenright}{\kern0pt}{\isacharparenright}{\kern0pt}\ {\isacharparenleft}{\kern0pt}\isavar{{\isasymGamma}}\ {\isacharbang}{\kern0pt}\ \isabound{i}{\isacharparenright}{\kern0pt}{\isacharparenright}{\kern0pt}{\isacharsemicolon}{\kern0pt}\ {\isasymAnd}\isabound{i}{\isachardot}{\kern0pt}\ \isavar{k}\ {\isasymle}\ \isabound{i}\ {\isasymLongrightarrow}\ \isavar{{\isasymsigma}{\isacharprime}{\kern0pt}}\ \isabound{i}\ {\isacharequal}{\kern0pt}\ \isavar{{\isasymsigma}}\ \isabound{i}{\isasymrbrakk}\ {\isasymLongrightarrow}\ \isaconst{gml{\isacharunderscore}{\kern0pt}jsig{\isachardot}{\kern0pt}gml{\isacharunderscore}{\kern0pt}TyEq}\ \isavar{sS}\ \isavar{sEq}\ \isavar{sMem}\ \isavar{W}\ \isavar{ent}\ \isavar{cT}\ \isavar{gU}\ \isavar{gBase}\ \isavar{{\isasymDelta}}\ {\isacharparenleft}{\kern0pt}\isavar{jsT}\ \isavar{{\isasymsigma}}\ \isavar{B}{\isacharparenright}{\kern0pt}\ {\isacharparenleft}{\kern0pt}\isavar{jsT}\ \isavar{{\isasymsigma}{\isacharprime}{\kern0pt}}\ \isavar{B}{\isacharparenright}{\kern0pt}\isasep\isanewline%
}%
\SNIP{Hybrids-Paper-Statements:thm:gml-s-general+1-22}{%
{\isasymlbrakk}\isaconst{gml{\isacharunderscore}{\kern0pt}jsig}\ \isavar{sS}\ \isavar{sEq}\ \isavar{sMem}\ \isavar{sAll}\ \isavar{W}\ \isavar{HS}\ \isavar{ent}\ \isavar{cT}\ \isavar{cO}\ \isavar{jsT}\ \isavar{jsO}\ \isavar{jV}\ \isavar{jlT}\ \isavar{jlO}\ \isavar{jiT}\ \isavar{jiO}\ \isavar{ji{\isadigit{2}}O}\ \isavar{gU}{\isacharsemicolon}{\kern0pt}\ \isaconst{gml{\isacharunderscore}{\kern0pt}jsig{\isachardot}{\kern0pt}gml{\isacharunderscore}{\kern0pt}El}\ \isavar{sS}\ \isavar{sMem}\ \isavar{W}\ \isavar{ent}\ \isavar{cT}\ \isavar{cO}\ \isavar{gU}\ \isavar{gBase}\ \isavar{{\isasymGamma}}\ \isavar{b}\ \isavar{B}{\isacharsemicolon}{\kern0pt}\ \isavar{k}\ {\isasymle}\ \isaconst{length}\ \isavar{{\isasymGamma}}{\isacharsemicolon}{\kern0pt}\ \isaconst{gml{\isacharunderscore}{\kern0pt}jsig{\isachardot}{\kern0pt}gml{\isacharunderscore}{\kern0pt}Mor}\ \isavar{sS}\ \isavar{sMem}\ \isavar{W}\ \isavar{ent}\ \isavar{cT}\ \isavar{cO}\ \isavar{gU}\ \isavar{gBase}\ \isavar{{\isasymDelta}}\ {\isacharparenleft}{\kern0pt}{\isasymlambda}\isabound{i}{\isachardot}{\kern0pt}\ \isavar{{\isasymsigma}}\ {\isacharparenleft}{\kern0pt}\isavar{k}\ {\isacharplus}{\kern0pt}\ \isabound{i}{\isacharparenright}{\kern0pt}{\isacharparenright}{\kern0pt}\ {\isacharparenleft}{\kern0pt}\isaconst{drop}\ \isavar{k}\ \isavar{{\isasymGamma}}{\isacharparenright}{\kern0pt}{\isacharsemicolon}{\kern0pt}\ {\isasymAnd}\isabound{i}{\isachardot}{\kern0pt}\ \isaconst{Suc}\ \isabound{i}\ {\isacharless}{\kern0pt}\ \isavar{k}\ {\isasymLongrightarrow}\ \isaconst{gml{\isacharunderscore}{\kern0pt}jsig{\isachardot}{\kern0pt}gml{\isacharunderscore}{\kern0pt}Ty}\ \isavar{sS}\ \isavar{sMem}\ \isavar{W}\ \isavar{ent}\ \isavar{cT}\ \isavar{gU}\ \isavar{gBase}\ {\isacharparenleft}{\kern0pt}\isaconst{drop}\ {\isacharparenleft}{\kern0pt}\isaconst{Suc}\ \isabound{i}{\isacharparenright}{\kern0pt}\ \isavar{{\isasymGamma}}{\isacharparenright}{\kern0pt}\ {\isacharparenleft}{\kern0pt}\isavar{{\isasymGamma}}\ {\isacharbang}{\kern0pt}\ \isabound{i}{\isacharparenright}{\kern0pt}{\isacharsemicolon}{\kern0pt}\ {\isasymAnd}\isabound{i}{\isachardot}{\kern0pt}\ \isabound{i}\ {\isacharless}{\kern0pt}\ \isavar{k}\ {\isasymLongrightarrow}\ \isaconst{gml{\isacharunderscore}{\kern0pt}jsig{\isachardot}{\kern0pt}gml{\isacharunderscore}{\kern0pt}ElEq}\ \isavar{sS}\ \isavar{sEq}\ \isavar{sMem}\ \isavar{W}\ \isavar{ent}\ \isavar{cT}\ \isavar{cO}\ \isavar{gU}\ \isavar{gBase}\ \isavar{{\isasymDelta}}\ {\isacharparenleft}{\kern0pt}\isavar{{\isasymsigma}}\ \isabound{i}{\isacharparenright}{\kern0pt}\ {\isacharparenleft}{\kern0pt}\isavar{{\isasymsigma}{\isacharprime}{\kern0pt}}\ \isabound{i}{\isacharparenright}{\kern0pt}\ {\isacharparenleft}{\kern0pt}\isavar{jsT}\ {\isacharparenleft}{\kern0pt}{\isasymlambda}\isabound{j}{\isachardot}{\kern0pt}\ \isavar{{\isasymsigma}}\ {\isacharparenleft}{\kern0pt}\isaconst{Suc}\ {\isacharparenleft}{\kern0pt}\isabound{i}\ {\isacharplus}{\kern0pt}\ \isabound{j}{\isacharparenright}{\kern0pt}{\isacharparenright}{\kern0pt}{\isacharparenright}{\kern0pt}\ {\isacharparenleft}{\kern0pt}\isavar{{\isasymGamma}}\ {\isacharbang}{\kern0pt}\ \isabound{i}{\isacharparenright}{\kern0pt}{\isacharparenright}{\kern0pt}{\isacharsemicolon}{\kern0pt}\ {\isasymAnd}\isabound{i}{\isachardot}{\kern0pt}\ \isavar{k}\ {\isasymle}\ \isabound{i}\ {\isasymLongrightarrow}\ \isavar{{\isasymsigma}{\isacharprime}{\kern0pt}}\ \isabound{i}\ {\isacharequal}{\kern0pt}\ \isavar{{\isasymsigma}}\ \isabound{i}{\isasymrbrakk}\ {\isasymLongrightarrow}\ \isaconst{gml{\isacharunderscore}{\kern0pt}jsig{\isachardot}{\kern0pt}gml{\isacharunderscore}{\kern0pt}ElEq}\ \isavar{sS}\ \isavar{sEq}\ \isavar{sMem}\ \isavar{W}\ \isavar{ent}\ \isavar{cT}\ \isavar{cO}\ \isavar{gU}\ \isavar{gBase}\ \isavar{{\isasymDelta}}\ {\isacharparenleft}{\kern0pt}\isavar{jsO}\ \isavar{{\isasymsigma}}\ \isavar{b}{\isacharparenright}{\kern0pt}\ {\isacharparenleft}{\kern0pt}\isavar{jsO}\ \isavar{{\isasymsigma}{\isacharprime}{\kern0pt}}\ \isavar{b}{\isacharparenright}{\kern0pt}\ {\isacharparenleft}{\kern0pt}\isavar{jsT}\ \isavar{{\isasymsigma}}\ \isavar{B}{\isacharparenright}{\kern0pt}}%
}%
\SNIP{Hybrids-Paper-Statements:thm:gml-ElS+2-0}{%
\isakeywordONE{thm}\isamarkupfalse%
\ gml{\isacharunderscore}{\kern0pt}ElS%
\isanewline%
}%
\SNIP{Hybrids-Paper-Statements:thm:gml-ElS+2-1}{%
\isa{{\isasymlbrakk}\isaconst{gml{\isacharunderscore}{\kern0pt}jsig}\ \isavar{sS}\ \isavar{sEq}\ \isavar{sMem}\ \isavar{sAll}\ \isavar{W}\ \isavar{HS}\ \isavar{ent}\ \isavar{cT}\ \isavar{cO}\ \isavar{jsT}\ \isavar{jsO}\ \isavar{jV}\ \isavar{jlT}\ \isavar{jlO}\ \isavar{jiT}\ \isavar{jiO}\ \isavar{ji{\isadigit{2}}O}\ \isavar{gU}{\isacharsemicolon}{\kern0pt}\ \isaconst{gml{\isacharunderscore}{\kern0pt}jsig{\isachardot}{\kern0pt}gml{\isacharunderscore}{\kern0pt}El}\ \isavar{sS}\ \isavar{sMem}\ \isavar{W}\ \isavar{ent}\ \isavar{cT}\ \isavar{cO}\ \isavar{gU}\ \isavar{gBase}\ \isavar{{\isasymGamma}}\ \isavar{a}\ \isavar{A}{\isacharsemicolon}{\kern0pt}\ \isaconst{gml{\isacharunderscore}{\kern0pt}jsig{\isachardot}{\kern0pt}gml{\isacharunderscore}{\kern0pt}ok}\ \isavar{sS}\ \isavar{sMem}\ \isavar{W}\ \isavar{ent}\ \isavar{cT}\ \isavar{gU}\ \isavar{gBase}\ \isavar{{\isasymDelta}}\ \isavar{{\isasymtau}}\ \isavar{{\isasymGamma}}{\isasymrbrakk}\ {\isasymLongrightarrow}\ \isavar{ent}\ \isavar{{\isasymDelta}}\ {\isacharparenleft}{\kern0pt}\isavar{sS}\ {\isacharparenleft}{\kern0pt}\isavar{cO}\ \isavar{{\isasymtau}}\ \isavar{gU}\ \isavar{a}{\isacharparenright}{\kern0pt}{\isacharparenright}{\kern0pt}}%
}%
\SNIP{Hybrids-Paper-Statements:thm:gml-fam2-M+2-0}{%
\isakeywordONE{thm}\isamarkupfalse%
\ gml{\isacharunderscore}{\kern0pt}fam{\isadigit{2}}{\isacharunderscore}{\kern0pt}M%
\isanewline%
}%
\SNIP{Hybrids-Paper-Statements:thm:gml-fam2-M+2-1}{%
\isa{{\isasymlbrakk}\isaconst{gml{\isacharunderscore}{\kern0pt}jsig}\ \isavar{sS}\ \isavar{sEq}\ \isavar{sMem}\ \isavar{sAll}\ \isavar{W}\ \isavar{HS}\ \isavar{ent}\ \isavar{cT}\ \isavar{cO}\ \isavar{jsT}\ \isavar{jsO}\ \isavar{jV}\ \isavar{jlT}\ \isavar{jlO}\ \isavar{jiT}\ \isavar{jiO}\ \isavar{ji{\isadigit{2}}O}\ \isavar{gU}{\isacharsemicolon}{\kern0pt}\ \isaconst{gml{\isacharunderscore}{\kern0pt}jsig{\isachardot}{\kern0pt}gml{\isacharunderscore}{\kern0pt}El}\ \isavar{sS}\ \isavar{sMem}\ \isavar{W}\ \isavar{ent}\ \isavar{cT}\ \isavar{cO}\ \isavar{gU}\ \isavar{gBase}\ {\isacharparenleft}{\kern0pt}\isavar{B}\ {\isacharhash}{\kern0pt}\ \isavar{A}\ {\isacharhash}{\kern0pt}\ \isavar{{\isasymGamma}}{\isacharparenright}{\kern0pt}\ \isavar{d}\ \isavar{D}{\isacharsemicolon}{\kern0pt}\ \isaconst{gml{\isacharunderscore}{\kern0pt}jsig{\isachardot}{\kern0pt}gml{\isacharunderscore}{\kern0pt}ok}\ \isavar{sS}\ \isavar{sMem}\ \isavar{W}\ \isavar{ent}\ \isavar{cT}\ \isavar{gU}\ \isavar{gBase}\ \isavar{{\isasymDelta}}\ \isavar{{\isasymtau}}\ \isavar{{\isasymGamma}}{\isacharsemicolon}{\kern0pt}\ \isaconst{wfcW}\ \isavar{W}\ \isavar{{\isasymDelta}{\isacharprime}{\kern0pt}}{\isacharsemicolon}{\kern0pt}\ {\isasymAnd}\isabound{{\isasymphi}}{\isachardot}{\kern0pt}\ \isavar{ent}\ \isavar{{\isasymDelta}}\ \isabound{{\isasymphi}}\ {\isasymLongrightarrow}\ \isavar{ent}\ \isavar{{\isasymDelta}{\isacharprime}{\kern0pt}}\ \isabound{{\isasymphi}}{\isacharsemicolon}{\kern0pt}\ \isavar{ent}\ \isavar{{\isasymDelta}{\isacharprime}{\kern0pt}}\ {\isacharparenleft}{\kern0pt}\isavar{sS}\ \isavar{x}{\isacharparenright}{\kern0pt}{\isacharsemicolon}{\kern0pt}\ \isavar{ent}\ \isavar{{\isasymDelta}{\isacharprime}{\kern0pt}}\ {\isacharparenleft}{\kern0pt}\isavar{sMem}\ \isavar{x}\ {\isacharparenleft}{\kern0pt}\isavar{cT}\ \isavar{{\isasymtau}}\ \isavar{gU}\ \isavar{A}{\isacharparenright}{\kern0pt}{\isacharparenright}{\kern0pt}{\isacharsemicolon}{\kern0pt}\ \isavar{ent}\ \isavar{{\isasymDelta}{\isacharprime}{\kern0pt}}\ {\isacharparenleft}{\kern0pt}\isavar{sS}\ \isavar{y}{\isacharparenright}{\kern0pt}{\isacharsemicolon}{\kern0pt}\ \isavar{ent}\ \isavar{{\isasymDelta}{\isacharprime}{\kern0pt}}\ {\isacharparenleft}{\kern0pt}\isavar{sMem}\ \isavar{y}\ {\isacharparenleft}{\kern0pt}\isaconst{bsub}\ \isavar{x}\ {\isacharparenleft}{\kern0pt}\isavar{cT}\ {\isacharparenleft}{\kern0pt}\isaconst{subf{\isacharunderscore}{\kern0pt}lift}\ {\isadigit{0}}\ {\isacharparenleft}{\kern0pt}\isaconst{Suc}\ {\isadigit{0}}{\isacharparenright}{\kern0pt}\ \isavar{{\isasymtau}}{\isacharparenright}{\kern0pt}\ {\isacharparenleft}{\kern0pt}\isaconst{lift}\ {\isadigit{0}}\ {\isacharparenleft}{\kern0pt}\isaconst{Suc}\ {\isadigit{0}}{\isacharparenright}{\kern0pt}\ \isavar{gU}{\isacharparenright}{\kern0pt}\ \isavar{B}{\isacharparenright}{\kern0pt}{\isacharparenright}{\kern0pt}{\isacharparenright}{\kern0pt}{\isasymrbrakk}\ {\isasymLongrightarrow}\ \isavar{ent}\ \isavar{{\isasymDelta}{\isacharprime}{\kern0pt}}\ {\isacharparenleft}{\kern0pt}\isavar{sMem}\ {\isacharparenleft}{\kern0pt}\isaconst{gml{\isacharunderscore}{\kern0pt}s{\isadigit{2}}}\ {\isacharparenleft}{\kern0pt}\isavar{cO}\ {\isacharparenleft}{\kern0pt}\isaconst{subf{\isacharunderscore}{\kern0pt}lift}\ {\isadigit{0}}\ {\isacharparenleft}{\kern0pt}\isaconst{Suc}\ {\isacharparenleft}{\kern0pt}\isaconst{Suc}\ {\isadigit{0}}{\isacharparenright}{\kern0pt}{\isacharparenright}{\kern0pt}\ \isavar{{\isasymtau}}{\isacharparenright}{\kern0pt}\ {\isacharparenleft}{\kern0pt}\isaconst{lift}\ {\isadigit{0}}\ {\isacharparenleft}{\kern0pt}\isaconst{Suc}\ {\isacharparenleft}{\kern0pt}\isaconst{Suc}\ {\isadigit{0}}{\isacharparenright}{\kern0pt}{\isacharparenright}{\kern0pt}\ \isavar{gU}{\isacharparenright}{\kern0pt}\ \isavar{d}{\isacharparenright}{\kern0pt}\ \isavar{x}\ \isavar{y}{\isacharparenright}{\kern0pt}\ {\isacharparenleft}{\kern0pt}\isavar{cT}\ {\isacharparenleft}{\kern0pt}\isaconst{case{\isacharunderscore}{\kern0pt}nat}\ \isavar{y}\ {\isacharparenleft}{\kern0pt}\isaconst{case{\isacharunderscore}{\kern0pt}nat}\ \isavar{x}\ \isavar{{\isasymtau}}{\isacharparenright}{\kern0pt}{\isacharparenright}{\kern0pt}\ \isavar{gU}\ \isavar{D}{\isacharparenright}{\kern0pt}{\isacharparenright}{\kern0pt}}%
}%
\SNIP{Hybrids-Paper-Statements:thm:gml-famT-Eq+2-0}{%
\isakeywordONE{thm}\isamarkupfalse%
\ gml{\isacharunderscore}{\kern0pt}famT{\isacharunderscore}{\kern0pt}Eq%
\isanewline%
}%
\SNIP{Hybrids-Paper-Statements:thm:gml-famT-Eq+2-1}{%
\isa{{\isasymlbrakk}\isaconst{gml{\isacharunderscore}{\kern0pt}jsig}\ \isavar{sS}\ \isavar{sEq}\ \isavar{sMem}\ \isavar{sAll}\ \isavar{W}\ \isavar{HS}\ \isavar{ent}\ \isavar{cT}\ \isavar{cO}\ \isavar{jsT}\ \isavar{jsO}\ \isavar{jV}\ \isavar{jlT}\ \isavar{jlO}\ \isavar{jiT}\ \isavar{jiO}\ \isavar{ji{\isadigit{2}}O}\ \isavar{gU}{\isacharsemicolon}{\kern0pt}\ \isaconst{gml{\isacharunderscore}{\kern0pt}jsig{\isachardot}{\kern0pt}gml{\isacharunderscore}{\kern0pt}TyEq}\ \isavar{sS}\ \isavar{sEq}\ \isavar{sMem}\ \isavar{W}\ \isavar{ent}\ \isavar{cT}\ \isavar{gU}\ \isavar{gBase}\ {\isacharparenleft}{\kern0pt}\isavar{A}\ {\isacharhash}{\kern0pt}\ \isavar{{\isasymGamma}}{\isacharparenright}{\kern0pt}\ \isavar{B}\ \isavar{B{\isacharprime}{\kern0pt}}{\isacharsemicolon}{\kern0pt}\ \isaconst{gml{\isacharunderscore}{\kern0pt}jsig{\isachardot}{\kern0pt}gml{\isacharunderscore}{\kern0pt}ok}\ \isavar{sS}\ \isavar{sMem}\ \isavar{W}\ \isavar{ent}\ \isavar{cT}\ \isavar{gU}\ \isavar{gBase}\ \isavar{{\isasymDelta}}\ \isavar{{\isasymtau}}\ \isavar{{\isasymGamma}}{\isacharsemicolon}{\kern0pt}\ \isaconst{wfcW}\ \isavar{W}\ \isavar{{\isasymDelta}{\isacharprime}{\kern0pt}}{\isacharsemicolon}{\kern0pt}\ {\isasymAnd}\isabound{{\isasymphi}}{\isachardot}{\kern0pt}\ \isavar{ent}\ \isavar{{\isasymDelta}}\ \isabound{{\isasymphi}}\ {\isasymLongrightarrow}\ \isavar{ent}\ \isavar{{\isasymDelta}{\isacharprime}{\kern0pt}}\ \isabound{{\isasymphi}}{\isacharsemicolon}{\kern0pt}\ \isavar{ent}\ \isavar{{\isasymDelta}{\isacharprime}{\kern0pt}}\ {\isacharparenleft}{\kern0pt}\isavar{sS}\ \isavar{x}{\isacharparenright}{\kern0pt}{\isacharsemicolon}{\kern0pt}\ \isavar{ent}\ \isavar{{\isasymDelta}{\isacharprime}{\kern0pt}}\ {\isacharparenleft}{\kern0pt}\isavar{sMem}\ \isavar{x}\ {\isacharparenleft}{\kern0pt}\isavar{cT}\ \isavar{{\isasymtau}}\ \isavar{gU}\ \isavar{A}{\isacharparenright}{\kern0pt}{\isacharparenright}{\kern0pt}{\isasymrbrakk}\ {\isasymLongrightarrow}\ \isavar{ent}\ \isavar{{\isasymDelta}{\isacharprime}{\kern0pt}}\ {\isacharparenleft}{\kern0pt}\isavar{sEq}\ {\isacharparenleft}{\kern0pt}\isaconst{bsub}\ \isavar{x}\ {\isacharparenleft}{\kern0pt}\isavar{cT}\ {\isacharparenleft}{\kern0pt}\isaconst{subf{\isacharunderscore}{\kern0pt}lift}\ {\isadigit{0}}\ {\isacharparenleft}{\kern0pt}\isaconst{Suc}\ {\isadigit{0}}{\isacharparenright}{\kern0pt}\ \isavar{{\isasymtau}}{\isacharparenright}{\kern0pt}\ {\isacharparenleft}{\kern0pt}\isaconst{lift}\ {\isadigit{0}}\ {\isacharparenleft}{\kern0pt}\isaconst{Suc}\ {\isadigit{0}}{\isacharparenright}{\kern0pt}\ \isavar{gU}{\isacharparenright}{\kern0pt}\ \isavar{B}{\isacharparenright}{\kern0pt}{\isacharparenright}{\kern0pt}\ {\isacharparenleft}{\kern0pt}\isaconst{bsub}\ \isavar{x}\ {\isacharparenleft}{\kern0pt}\isavar{cT}\ {\isacharparenleft}{\kern0pt}\isaconst{subf{\isacharunderscore}{\kern0pt}lift}\ {\isadigit{0}}\ {\isacharparenleft}{\kern0pt}\isaconst{Suc}\ {\isadigit{0}}{\isacharparenright}{\kern0pt}\ \isavar{{\isasymtau}}{\isacharparenright}{\kern0pt}\ {\isacharparenleft}{\kern0pt}\isaconst{lift}\ {\isadigit{0}}\ {\isacharparenleft}{\kern0pt}\isaconst{Suc}\ {\isadigit{0}}{\isacharparenright}{\kern0pt}\ \isavar{gU}{\isacharparenright}{\kern0pt}\ \isavar{B{\isacharprime}{\kern0pt}}{\isacharparenright}{\kern0pt}{\isacharparenright}{\kern0pt}{\isacharparenright}{\kern0pt}}%
}%
\SNIP{Hybrids-Paper-Statements:thm:gml-fam-Eq+2-0}{%
\isakeywordONE{thm}\isamarkupfalse%
\ gml{\isacharunderscore}{\kern0pt}fam{\isacharunderscore}{\kern0pt}Eq%
\isanewline%
}%
\SNIP{Hybrids-Paper-Statements:thm:gml-fam-Eq+2-1}{%
\isa{{\isasymlbrakk}\isaconst{gml{\isacharunderscore}{\kern0pt}jsig}\ \isavar{sS}\ \isavar{sEq}\ \isavar{sMem}\ \isavar{sAll}\ \isavar{W}\ \isavar{HS}\ \isavar{ent}\ \isavar{cT}\ \isavar{cO}\ \isavar{jsT}\ \isavar{jsO}\ \isavar{jV}\ \isavar{jlT}\ \isavar{jlO}\ \isavar{jiT}\ \isavar{jiO}\ \isavar{ji{\isadigit{2}}O}\ \isavar{gU}{\isacharsemicolon}{\kern0pt}\ \isaconst{gml{\isacharunderscore}{\kern0pt}jsig{\isachardot}{\kern0pt}gml{\isacharunderscore}{\kern0pt}ElEq}\ \isavar{sS}\ \isavar{sEq}\ \isavar{sMem}\ \isavar{W}\ \isavar{ent}\ \isavar{cT}\ \isavar{cO}\ \isavar{gU}\ \isavar{gBase}\ {\isacharparenleft}{\kern0pt}\isavar{A}\ {\isacharhash}{\kern0pt}\ \isavar{{\isasymGamma}}{\isacharparenright}{\kern0pt}\ \isavar{b}\ \isavar{b{\isacharprime}{\kern0pt}}\ \isavar{B}{\isacharsemicolon}{\kern0pt}\ \isaconst{gml{\isacharunderscore}{\kern0pt}jsig{\isachardot}{\kern0pt}gml{\isacharunderscore}{\kern0pt}ok}\ \isavar{sS}\ \isavar{sMem}\ \isavar{W}\ \isavar{ent}\ \isavar{cT}\ \isavar{gU}\ \isavar{gBase}\ \isavar{{\isasymDelta}}\ \isavar{{\isasymtau}}\ \isavar{{\isasymGamma}}{\isacharsemicolon}{\kern0pt}\ \isaconst{wfcW}\ \isavar{W}\ \isavar{{\isasymDelta}{\isacharprime}{\kern0pt}}{\isacharsemicolon}{\kern0pt}\ {\isasymAnd}\isabound{{\isasymphi}}{\isachardot}{\kern0pt}\ \isavar{ent}\ \isavar{{\isasymDelta}}\ \isabound{{\isasymphi}}\ {\isasymLongrightarrow}\ \isavar{ent}\ \isavar{{\isasymDelta}{\isacharprime}{\kern0pt}}\ \isabound{{\isasymphi}}{\isacharsemicolon}{\kern0pt}\ \isavar{ent}\ \isavar{{\isasymDelta}{\isacharprime}{\kern0pt}}\ {\isacharparenleft}{\kern0pt}\isavar{sS}\ \isavar{x}{\isacharparenright}{\kern0pt}{\isacharsemicolon}{\kern0pt}\ \isavar{ent}\ \isavar{{\isasymDelta}{\isacharprime}{\kern0pt}}\ {\isacharparenleft}{\kern0pt}\isavar{sMem}\ \isavar{x}\ {\isacharparenleft}{\kern0pt}\isavar{cT}\ \isavar{{\isasymtau}}\ \isavar{gU}\ \isavar{A}{\isacharparenright}{\kern0pt}{\isacharparenright}{\kern0pt}{\isasymrbrakk}\ {\isasymLongrightarrow}\ \isavar{ent}\ \isavar{{\isasymDelta}{\isacharprime}{\kern0pt}}\ {\isacharparenleft}{\kern0pt}\isavar{sEq}\ {\isacharparenleft}{\kern0pt}\isaconst{bsub}\ \isavar{x}\ {\isacharparenleft}{\kern0pt}\isavar{cO}\ {\isacharparenleft}{\kern0pt}\isaconst{subf{\isacharunderscore}{\kern0pt}lift}\ {\isadigit{0}}\ {\isacharparenleft}{\kern0pt}\isaconst{Suc}\ {\isadigit{0}}{\isacharparenright}{\kern0pt}\ \isavar{{\isasymtau}}{\isacharparenright}{\kern0pt}\ {\isacharparenleft}{\kern0pt}\isaconst{lift}\ {\isadigit{0}}\ {\isacharparenleft}{\kern0pt}\isaconst{Suc}\ {\isadigit{0}}{\isacharparenright}{\kern0pt}\ \isavar{gU}{\isacharparenright}{\kern0pt}\ \isavar{b}{\isacharparenright}{\kern0pt}{\isacharparenright}{\kern0pt}\ {\isacharparenleft}{\kern0pt}\isaconst{bsub}\ \isavar{x}\ {\isacharparenleft}{\kern0pt}\isavar{cO}\ {\isacharparenleft}{\kern0pt}\isaconst{subf{\isacharunderscore}{\kern0pt}lift}\ {\isadigit{0}}\ {\isacharparenleft}{\kern0pt}\isaconst{Suc}\ {\isadigit{0}}{\isacharparenright}{\kern0pt}\ \isavar{{\isasymtau}}{\isacharparenright}{\kern0pt}\ {\isacharparenleft}{\kern0pt}\isaconst{lift}\ {\isadigit{0}}\ {\isacharparenleft}{\kern0pt}\isaconst{Suc}\ {\isadigit{0}}{\isacharparenright}{\kern0pt}\ \isavar{gU}{\isacharparenright}{\kern0pt}\ \isavar{b{\isacharprime}{\kern0pt}}{\isacharparenright}{\kern0pt}{\isacharparenright}{\kern0pt}{\isacharparenright}{\kern0pt}}%
}%
\SNIP{Hybrids-Paper-Statements:thm:gml-fam-M+2-0}{%
\isakeywordONE{thm}\isamarkupfalse%
\ gml{\isacharunderscore}{\kern0pt}fam{\isacharunderscore}{\kern0pt}M%
\isanewline%
}%
\SNIP{Hybrids-Paper-Statements:thm:gml-fam-M+2-1}{%
\isa{{\isasymlbrakk}\isaconst{gml{\isacharunderscore}{\kern0pt}jsig}\ \isavar{sS}\ \isavar{sEq}\ \isavar{sMem}\ \isavar{sAll}\ \isavar{W}\ \isavar{HS}\ \isavar{ent}\ \isavar{cT}\ \isavar{cO}\ \isavar{jsT}\ \isavar{jsO}\ \isavar{jV}\ \isavar{jlT}\ \isavar{jlO}\ \isavar{jiT}\ \isavar{jiO}\ \isavar{ji{\isadigit{2}}O}\ \isavar{gU}{\isacharsemicolon}{\kern0pt}\ \isaconst{gml{\isacharunderscore}{\kern0pt}jsig{\isachardot}{\kern0pt}gml{\isacharunderscore}{\kern0pt}El}\ \isavar{sS}\ \isavar{sMem}\ \isavar{W}\ \isavar{ent}\ \isavar{cT}\ \isavar{cO}\ \isavar{gU}\ \isavar{gBase}\ {\isacharparenleft}{\kern0pt}\isavar{A}\ {\isacharhash}{\kern0pt}\ \isavar{{\isasymGamma}}{\isacharparenright}{\kern0pt}\ \isavar{b}\ \isavar{B}{\isacharsemicolon}{\kern0pt}\ \isaconst{gml{\isacharunderscore}{\kern0pt}jsig{\isachardot}{\kern0pt}gml{\isacharunderscore}{\kern0pt}ok}\ \isavar{sS}\ \isavar{sMem}\ \isavar{W}\ \isavar{ent}\ \isavar{cT}\ \isavar{gU}\ \isavar{gBase}\ \isavar{{\isasymDelta}}\ \isavar{{\isasymtau}}\ \isavar{{\isasymGamma}}{\isacharsemicolon}{\kern0pt}\ \isaconst{wfcW}\ \isavar{W}\ \isavar{{\isasymDelta}{\isacharprime}{\kern0pt}}{\isacharsemicolon}{\kern0pt}\ {\isasymAnd}\isabound{{\isasymphi}}{\isachardot}{\kern0pt}\ \isavar{ent}\ \isavar{{\isasymDelta}}\ \isabound{{\isasymphi}}\ {\isasymLongrightarrow}\ \isavar{ent}\ \isavar{{\isasymDelta}{\isacharprime}{\kern0pt}}\ \isabound{{\isasymphi}}{\isacharsemicolon}{\kern0pt}\ \isavar{ent}\ \isavar{{\isasymDelta}{\isacharprime}{\kern0pt}}\ {\isacharparenleft}{\kern0pt}\isavar{sS}\ \isavar{x}{\isacharparenright}{\kern0pt}{\isacharsemicolon}{\kern0pt}\ \isavar{ent}\ \isavar{{\isasymDelta}{\isacharprime}{\kern0pt}}\ {\isacharparenleft}{\kern0pt}\isavar{sMem}\ \isavar{x}\ {\isacharparenleft}{\kern0pt}\isavar{cT}\ \isavar{{\isasymtau}}\ \isavar{gU}\ \isavar{A}{\isacharparenright}{\kern0pt}{\isacharparenright}{\kern0pt}{\isasymrbrakk}\ {\isasymLongrightarrow}\ \isavar{ent}\ \isavar{{\isasymDelta}{\isacharprime}{\kern0pt}}\ {\isacharparenleft}{\kern0pt}\isavar{sMem}\ {\isacharparenleft}{\kern0pt}\isaconst{bsub}\ \isavar{x}\ {\isacharparenleft}{\kern0pt}\isavar{cO}\ {\isacharparenleft}{\kern0pt}\isaconst{subf{\isacharunderscore}{\kern0pt}lift}\ {\isadigit{0}}\ {\isacharparenleft}{\kern0pt}\isaconst{Suc}\ {\isadigit{0}}{\isacharparenright}{\kern0pt}\ \isavar{{\isasymtau}}{\isacharparenright}{\kern0pt}\ {\isacharparenleft}{\kern0pt}\isaconst{lift}\ {\isadigit{0}}\ {\isacharparenleft}{\kern0pt}\isaconst{Suc}\ {\isadigit{0}}{\isacharparenright}{\kern0pt}\ \isavar{gU}{\isacharparenright}{\kern0pt}\ \isavar{b}{\isacharparenright}{\kern0pt}{\isacharparenright}{\kern0pt}\ {\isacharparenleft}{\kern0pt}\isaconst{bsub}\ \isavar{x}\ {\isacharparenleft}{\kern0pt}\isavar{cT}\ {\isacharparenleft}{\kern0pt}\isaconst{subf{\isacharunderscore}{\kern0pt}lift}\ {\isadigit{0}}\ {\isacharparenleft}{\kern0pt}\isaconst{Suc}\ {\isadigit{0}}{\isacharparenright}{\kern0pt}\ \isavar{{\isasymtau}}{\isacharparenright}{\kern0pt}\ {\isacharparenleft}{\kern0pt}\isaconst{lift}\ {\isadigit{0}}\ {\isacharparenleft}{\kern0pt}\isaconst{Suc}\ {\isadigit{0}}{\isacharparenright}{\kern0pt}\ \isavar{gU}{\isacharparenright}{\kern0pt}\ \isavar{B}{\isacharparenright}{\kern0pt}{\isacharparenright}{\kern0pt}{\isacharparenright}{\kern0pt}}%
}%
\SNIP{Hybrids-Paper-Statements:thm:gml-fam-S+2-0}{%
\isakeywordONE{thm}\isamarkupfalse%
\ gml{\isacharunderscore}{\kern0pt}fam{\isacharunderscore}{\kern0pt}S%
\isanewline%
}%
\SNIP{Hybrids-Paper-Statements:thm:gml-fam-S+2-1}{%
\isa{{\isasymlbrakk}\isaconst{gml{\isacharunderscore}{\kern0pt}jsig}\ \isavar{sS}\ \isavar{sEq}\ \isavar{sMem}\ \isavar{sAll}\ \isavar{W}\ \isavar{HS}\ \isavar{ent}\ \isavar{cT}\ \isavar{cO}\ \isavar{jsT}\ \isavar{jsO}\ \isavar{jV}\ \isavar{jlT}\ \isavar{jlO}\ \isavar{jiT}\ \isavar{jiO}\ \isavar{ji{\isadigit{2}}O}\ \isavar{gU}{\isacharsemicolon}{\kern0pt}\ \isaconst{gml{\isacharunderscore}{\kern0pt}jsig{\isachardot}{\kern0pt}gml{\isacharunderscore}{\kern0pt}Ty}\ \isavar{sS}\ \isavar{sMem}\ \isavar{W}\ \isavar{ent}\ \isavar{cT}\ \isavar{gU}\ \isavar{gBase}\ {\isacharparenleft}{\kern0pt}\isavar{A}\ {\isacharhash}{\kern0pt}\ \isavar{{\isasymGamma}}{\isacharparenright}{\kern0pt}\ \isavar{B}{\isacharsemicolon}{\kern0pt}\ \isaconst{gml{\isacharunderscore}{\kern0pt}jsig{\isachardot}{\kern0pt}gml{\isacharunderscore}{\kern0pt}ok}\ \isavar{sS}\ \isavar{sMem}\ \isavar{W}\ \isavar{ent}\ \isavar{cT}\ \isavar{gU}\ \isavar{gBase}\ \isavar{{\isasymDelta}}\ \isavar{{\isasymtau}}\ \isavar{{\isasymGamma}}{\isacharsemicolon}{\kern0pt}\ \isaconst{wfcW}\ \isavar{W}\ \isavar{{\isasymDelta}{\isacharprime}{\kern0pt}}{\isacharsemicolon}{\kern0pt}\ {\isasymAnd}\isabound{{\isasymphi}}{\isachardot}{\kern0pt}\ \isavar{ent}\ \isavar{{\isasymDelta}}\ \isabound{{\isasymphi}}\ {\isasymLongrightarrow}\ \isavar{ent}\ \isavar{{\isasymDelta}{\isacharprime}{\kern0pt}}\ \isabound{{\isasymphi}}{\isacharsemicolon}{\kern0pt}\ \isavar{ent}\ \isavar{{\isasymDelta}{\isacharprime}{\kern0pt}}\ {\isacharparenleft}{\kern0pt}\isavar{sS}\ \isavar{x}{\isacharparenright}{\kern0pt}{\isacharsemicolon}{\kern0pt}\ \isavar{ent}\ \isavar{{\isasymDelta}{\isacharprime}{\kern0pt}}\ {\isacharparenleft}{\kern0pt}\isavar{sMem}\ \isavar{x}\ {\isacharparenleft}{\kern0pt}\isavar{cT}\ \isavar{{\isasymtau}}\ \isavar{gU}\ \isavar{A}{\isacharparenright}{\kern0pt}{\isacharparenright}{\kern0pt}{\isasymrbrakk}\ {\isasymLongrightarrow}\ \isavar{ent}\ \isavar{{\isasymDelta}{\isacharprime}{\kern0pt}}\ {\isacharparenleft}{\kern0pt}\isavar{sS}\ {\isacharparenleft}{\kern0pt}\isaconst{bsub}\ \isavar{x}\ {\isacharparenleft}{\kern0pt}\isavar{cT}\ {\isacharparenleft}{\kern0pt}\isaconst{subf{\isacharunderscore}{\kern0pt}lift}\ {\isadigit{0}}\ {\isacharparenleft}{\kern0pt}\isaconst{Suc}\ {\isadigit{0}}{\isacharparenright}{\kern0pt}\ \isavar{{\isasymtau}}{\isacharparenright}{\kern0pt}\ {\isacharparenleft}{\kern0pt}\isaconst{lift}\ {\isadigit{0}}\ {\isacharparenleft}{\kern0pt}\isaconst{Suc}\ {\isadigit{0}}{\isacharparenright}{\kern0pt}\ \isavar{gU}{\isacharparenright}{\kern0pt}\ \isavar{B}{\isacharparenright}{\kern0pt}{\isacharparenright}{\kern0pt}{\isacharparenright}{\kern0pt}}%
}%
\SNIP{Hybrids-Paper-Statements:thm:gml-inst-eq+2-0}{%
\isakeywordONE{thm}\isamarkupfalse%
\ gml{\isacharunderscore}{\kern0pt}inst{\isacharunderscore}{\kern0pt}eq%
\isanewline%
}%
\SNIP{Hybrids-Paper-Statements:thm:gml-inst-eq+2-1}{%
\isa{\isaconst{gml{\isacharunderscore}{\kern0pt}jsig}\ \isavar{sS}\ \isavar{sEq}\ \isavar{sMem}\ \isavar{sAll}\ \isavar{W}\ \isavar{HS}\ \isavar{ent}\ \isavar{cT}\ \isavar{cO}\ \isavar{jsT}\ \isavar{jsO}\ \isavar{jV}\ \isavar{jlT}\ \isavar{jlO}\ \isavar{jiT}\ \isavar{jiO}\ \isavar{ji{\isadigit{2}}O}\ \isavar{gU}\ {\isasymLongrightarrow}\ \isavar{cT}\ \isavar{{\isasymtau}}\ \isavar{gU}\ {\isacharparenleft}{\kern0pt}\isavar{jiT}\ \isavar{a}\ \isavar{B}{\isacharparenright}{\kern0pt}\ {\isacharequal}{\kern0pt}\ \isaconst{bsub}\ {\isacharparenleft}{\kern0pt}\isavar{cO}\ \isavar{{\isasymtau}}\ \isavar{gU}\ \isavar{a}{\isacharparenright}{\kern0pt}\ {\isacharparenleft}{\kern0pt}\isavar{cT}\ {\isacharparenleft}{\kern0pt}\isaconst{subf{\isacharunderscore}{\kern0pt}lift}\ {\isadigit{0}}\ {\isacharparenleft}{\kern0pt}\isaconst{Suc}\ {\isadigit{0}}{\isacharparenright}{\kern0pt}\ \isavar{{\isasymtau}}{\isacharparenright}{\kern0pt}\ {\isacharparenleft}{\kern0pt}\isaconst{lift}\ {\isadigit{0}}\ {\isacharparenleft}{\kern0pt}\isaconst{Suc}\ {\isadigit{0}}{\isacharparenright}{\kern0pt}\ \isavar{gU}{\isacharparenright}{\kern0pt}\ \isavar{B}{\isacharparenright}{\kern0pt}\isasep\isanewline%
}%
\SNIP{Hybrids-Paper-Statements:thm:gml-inst-eq+2-2}{%
\isaconst{gml{\isacharunderscore}{\kern0pt}jsig}\ \isavar{sS}\ \isavar{sEq}\ \isavar{sMem}\ \isavar{sAll}\ \isavar{W}\ \isavar{HS}\ \isavar{ent}\ \isavar{cT}\ \isavar{cO}\ \isavar{jsT}\ \isavar{jsO}\ \isavar{jV}\ \isavar{jlT}\ \isavar{jlO}\ \isavar{jiT}\ \isavar{jiO}\ \isavar{ji{\isadigit{2}}O}\ \isavar{gU}\ {\isasymLongrightarrow}\ \isavar{cO}\ \isavar{{\isasymtau}}\ \isavar{gU}\ {\isacharparenleft}{\kern0pt}\isavar{jiO}\ \isavar{a}\ \isavar{b}{\isacharparenright}{\kern0pt}\ {\isacharequal}{\kern0pt}\ \isaconst{bsub}\ {\isacharparenleft}{\kern0pt}\isavar{cO}\ \isavar{{\isasymtau}}\ \isavar{gU}\ \isavar{a}{\isacharparenright}{\kern0pt}\ {\isacharparenleft}{\kern0pt}\isavar{cO}\ {\isacharparenleft}{\kern0pt}\isaconst{subf{\isacharunderscore}{\kern0pt}lift}\ {\isadigit{0}}\ {\isacharparenleft}{\kern0pt}\isaconst{Suc}\ {\isadigit{0}}{\isacharparenright}{\kern0pt}\ \isavar{{\isasymtau}}{\isacharparenright}{\kern0pt}\ {\isacharparenleft}{\kern0pt}\isaconst{lift}\ {\isadigit{0}}\ {\isacharparenleft}{\kern0pt}\isaconst{Suc}\ {\isadigit{0}}{\isacharparenright}{\kern0pt}\ \isavar{gU}{\isacharparenright}{\kern0pt}\ \isavar{b}{\isacharparenright}{\kern0pt}}%
}%
\SNIP{Hybrids-Paper-Statements:thm:gml-inst-eq'+2-0}{%
\isakeywordONE{thm}\isamarkupfalse%
\ gml{\isacharunderscore}{\kern0pt}inst{\isacharunderscore}{\kern0pt}eq{\isacharprime}{\kern0pt}%
\isanewline%
}%
\SNIP{Hybrids-Paper-Statements:thm:gml-inst-eq'+2-1}{%
\isa{\isaconst{gml{\isacharunderscore}{\kern0pt}jsig}\ \isavar{sS}\ \isavar{sEq}\ \isavar{sMem}\ \isavar{sAll}\ \isavar{W}\ \isavar{HS}\ \isavar{ent}\ \isavar{cT}\ \isavar{cO}\ \isavar{jsT}\ \isavar{jsO}\ \isavar{jV}\ \isavar{jlT}\ \isavar{jlO}\ \isavar{jiT}\ \isavar{jiO}\ \isavar{ji{\isadigit{2}}O}\ \isavar{gU}\ {\isasymLongrightarrow}\ \isavar{cT}\ \isavar{{\isasymtau}}\ \isavar{gU}\ {\isacharparenleft}{\kern0pt}\isavar{jiT}\ \isavar{a}\ \isavar{B}{\isacharparenright}{\kern0pt}\ {\isacharequal}{\kern0pt}\ \isavar{cT}\ {\isacharparenleft}{\kern0pt}\isaconst{case{\isacharunderscore}{\kern0pt}nat}\ {\isacharparenleft}{\kern0pt}\isavar{cO}\ \isavar{{\isasymtau}}\ \isavar{gU}\ \isavar{a}{\isacharparenright}{\kern0pt}\ \isavar{{\isasymtau}}{\isacharparenright}{\kern0pt}\ \isavar{gU}\ \isavar{B}\isasep\isanewline%
}%
\SNIP{Hybrids-Paper-Statements:thm:gml-inst-eq'+2-2}{%
\isaconst{gml{\isacharunderscore}{\kern0pt}jsig}\ \isavar{sS}\ \isavar{sEq}\ \isavar{sMem}\ \isavar{sAll}\ \isavar{W}\ \isavar{HS}\ \isavar{ent}\ \isavar{cT}\ \isavar{cO}\ \isavar{jsT}\ \isavar{jsO}\ \isavar{jV}\ \isavar{jlT}\ \isavar{jlO}\ \isavar{jiT}\ \isavar{jiO}\ \isavar{ji{\isadigit{2}}O}\ \isavar{gU}\ {\isasymLongrightarrow}\ \isavar{cO}\ \isavar{{\isasymtau}}\ \isavar{gU}\ {\isacharparenleft}{\kern0pt}\isavar{jiO}\ \isavar{a}\ \isavar{b}{\isacharparenright}{\kern0pt}\ {\isacharequal}{\kern0pt}\ \isavar{cO}\ {\isacharparenleft}{\kern0pt}\isaconst{case{\isacharunderscore}{\kern0pt}nat}\ {\isacharparenleft}{\kern0pt}\isavar{cO}\ \isavar{{\isasymtau}}\ \isavar{gU}\ \isavar{a}{\isacharparenright}{\kern0pt}\ \isavar{{\isasymtau}}{\isacharparenright}{\kern0pt}\ \isavar{gU}\ \isavar{b}}%
}%
\SNIP{Hybrids-Paper-Statements:thm:gml-ok-Wsl+2-0}{%
\isakeywordONE{thm}\isamarkupfalse%
\ gml{\isacharunderscore}{\kern0pt}ok{\isacharunderscore}{\kern0pt}Wsl%
\isanewline%
}%
\SNIP{Hybrids-Paper-Statements:thm:gml-ok-Wsl+2-1}{%
\isa{{\isasymlbrakk}\isaconst{gml{\isacharunderscore}{\kern0pt}jsig}\ \isavar{sS}\ \isavar{sEq}\ \isavar{sMem}\ \isavar{sAll}\ \isavar{W}\ \isavar{HS}\ \isavar{ent}\ \isavar{cT}\ \isavar{cO}\ \isavar{jsT}\ \isavar{jsO}\ \isavar{jV}\ \isavar{jlT}\ \isavar{jlO}\ \isavar{jiT}\ \isavar{jiO}\ \isavar{ji{\isadigit{2}}O}\ \isavar{gU}{\isacharsemicolon}{\kern0pt}\ \isaconst{gml{\isacharunderscore}{\kern0pt}jsig{\isachardot}{\kern0pt}gml{\isacharunderscore}{\kern0pt}ok}\ \isavar{sS}\ \isavar{sMem}\ \isavar{W}\ \isavar{ent}\ \isavar{cT}\ \isavar{gU}\ \isavar{gBase}\ \isavar{{\isasymDelta}}\ \isavar{{\isasymtau}}\ \isavar{{\isasymGamma}}{\isasymrbrakk}\ {\isasymLongrightarrow}\ \isavar{W}\ {\isacharparenleft}{\kern0pt}\isavar{cT}\ {\isacharparenleft}{\kern0pt}\isaconst{subf{\isacharunderscore}{\kern0pt}lift}\ {\isadigit{0}}\ {\isacharparenleft}{\kern0pt}\isaconst{Suc}\ {\isadigit{0}}{\isacharparenright}{\kern0pt}\ \isavar{{\isasymtau}}{\isacharparenright}{\kern0pt}\ {\isacharparenleft}{\kern0pt}\isaconst{lift}\ {\isadigit{0}}\ {\isacharparenleft}{\kern0pt}\isaconst{Suc}\ {\isadigit{0}}{\isacharparenright}{\kern0pt}\ \isavar{gU}{\isacharparenright}{\kern0pt}\ \isavar{A}{\isacharparenright}{\kern0pt}\isasep\isanewline%
}%
\SNIP{Hybrids-Paper-Statements:thm:gml-ok-Wsl+2-2}{%
{\isasymlbrakk}\isaconst{gml{\isacharunderscore}{\kern0pt}jsig}\ \isavar{sS}\ \isavar{sEq}\ \isavar{sMem}\ \isavar{sAll}\ \isavar{W}\ \isavar{HS}\ \isavar{ent}\ \isavar{cT}\ \isavar{cO}\ \isavar{jsT}\ \isavar{jsO}\ \isavar{jV}\ \isavar{jlT}\ \isavar{jlO}\ \isavar{jiT}\ \isavar{jiO}\ \isavar{ji{\isadigit{2}}O}\ \isavar{gU}{\isacharsemicolon}{\kern0pt}\ \isaconst{gml{\isacharunderscore}{\kern0pt}jsig{\isachardot}{\kern0pt}gml{\isacharunderscore}{\kern0pt}ok}\ \isavar{sS}\ \isavar{sMem}\ \isavar{W}\ \isavar{ent}\ \isavar{cT}\ \isavar{gU}\ \isavar{gBase}\ \isavar{{\isasymDelta}}\ \isavar{{\isasymtau}}\ \isavar{{\isasymGamma}}{\isasymrbrakk}\ {\isasymLongrightarrow}\ \isavar{W}\ {\isacharparenleft}{\kern0pt}\isavar{cO}\ {\isacharparenleft}{\kern0pt}\isaconst{subf{\isacharunderscore}{\kern0pt}lift}\ {\isadigit{0}}\ {\isacharparenleft}{\kern0pt}\isaconst{Suc}\ {\isadigit{0}}{\isacharparenright}{\kern0pt}\ \isavar{{\isasymtau}}{\isacharparenright}{\kern0pt}\ {\isacharparenleft}{\kern0pt}\isaconst{lift}\ {\isadigit{0}}\ {\isacharparenleft}{\kern0pt}\isaconst{Suc}\ {\isadigit{0}}{\isacharparenright}{\kern0pt}\ \isavar{gU}{\isacharparenright}{\kern0pt}\ \isavar{a}{\isacharparenright}{\kern0pt}}%
}%
\SNIP{Hybrids-Paper-Statements:thm:gml-ok-ext+2-0}{%
\isakeywordONE{thm}\isamarkupfalse%
\ gml{\isacharunderscore}{\kern0pt}ok{\isacharunderscore}{\kern0pt}ext%
\isanewline%
}%
\SNIP{Hybrids-Paper-Statements:thm:gml-ok-ext+2-1}{%
\isa{{\isasymlbrakk}\isaconst{gml{\isacharunderscore}{\kern0pt}jsig}\ \isavar{sS}\ \isavar{sEq}\ \isavar{sMem}\ \isavar{sAll}\ \isavar{W}\ \isavar{HS}\ \isavar{ent}\ \isavar{cT}\ \isavar{cO}\ \isavar{jsT}\ \isavar{jsO}\ \isavar{jV}\ \isavar{jlT}\ \isavar{jlO}\ \isavar{jiT}\ \isavar{jiO}\ \isavar{ji{\isadigit{2}}O}\ \isavar{gU}{\isacharsemicolon}{\kern0pt}\ \isaconst{gml{\isacharunderscore}{\kern0pt}jsig{\isachardot}{\kern0pt}gml{\isacharunderscore}{\kern0pt}ok}\ \isavar{sS}\ \isavar{sMem}\ \isavar{W}\ \isavar{ent}\ \isavar{cT}\ \isavar{gU}\ \isavar{gBase}\ \isavar{{\isasymDelta}}\ \isavar{{\isasymtau}}\ \isavar{{\isasymGamma}}{\isacharsemicolon}{\kern0pt}\ \isaconst{wfcW}\ \isavar{W}\ \isavar{{\isasymDelta}{\isacharprime}{\kern0pt}}{\isacharsemicolon}{\kern0pt}\ {\isasymAnd}\isabound{{\isasymphi}}{\isachardot}{\kern0pt}\ \isavar{ent}\ \isavar{{\isasymDelta}}\ \isabound{{\isasymphi}}\ {\isasymLongrightarrow}\ \isavar{ent}\ \isavar{{\isasymDelta}{\isacharprime}{\kern0pt}}\ \isabound{{\isasymphi}}{\isacharsemicolon}{\kern0pt}\ \isavar{ent}\ \isavar{{\isasymDelta}{\isacharprime}{\kern0pt}}\ {\isacharparenleft}{\kern0pt}\isavar{sS}\ \isavar{x}{\isacharparenright}{\kern0pt}{\isacharsemicolon}{\kern0pt}\ \isavar{ent}\ \isavar{{\isasymDelta}{\isacharprime}{\kern0pt}}\ {\isacharparenleft}{\kern0pt}\isavar{sMem}\ \isavar{x}\ {\isacharparenleft}{\kern0pt}\isavar{cT}\ \isavar{{\isasymtau}}\ \isavar{gU}\ \isavar{A}{\isacharparenright}{\kern0pt}{\isacharparenright}{\kern0pt}{\isasymrbrakk}\ {\isasymLongrightarrow}\ \isaconst{gml{\isacharunderscore}{\kern0pt}jsig{\isachardot}{\kern0pt}gml{\isacharunderscore}{\kern0pt}ok}\ \isavar{sS}\ \isavar{sMem}\ \isavar{W}\ \isavar{ent}\ \isavar{cT}\ \isavar{gU}\ \isavar{gBase}\ \isavar{{\isasymDelta}{\isacharprime}{\kern0pt}}\ {\isacharparenleft}{\kern0pt}\isaconst{case{\isacharunderscore}{\kern0pt}nat}\ \isavar{x}\ \isavar{{\isasymtau}}{\isacharparenright}{\kern0pt}\ {\isacharparenleft}{\kern0pt}\isavar{A}\ {\isacharhash}{\kern0pt}\ \isavar{{\isasymGamma}}{\isacharparenright}{\kern0pt}}%
}%
\SNIP{Hybrids-Paper-Statements:thm:gml-ok-hd+2-0}{%
\isakeywordONE{thm}\isamarkupfalse%
\ gml{\isacharunderscore}{\kern0pt}ok{\isacharunderscore}{\kern0pt}hd%
\isanewline%
}%
\SNIP{Hybrids-Paper-Statements:thm:gml-ok-hd+2-1}{%
\isa{{\isasymlbrakk}\isaconst{gml{\isacharunderscore}{\kern0pt}jsig}\ \isavar{sS}\ \isavar{sEq}\ \isavar{sMem}\ \isavar{sAll}\ \isavar{W}\ \isavar{HS}\ \isavar{ent}\ \isavar{cT}\ \isavar{cO}\ \isavar{jsT}\ \isavar{jsO}\ \isavar{jV}\ \isavar{jlT}\ \isavar{jlO}\ \isavar{jiT}\ \isavar{jiO}\ \isavar{ji{\isadigit{2}}O}\ \isavar{gU}{\isacharsemicolon}{\kern0pt}\ \isaconst{gml{\isacharunderscore}{\kern0pt}jsig{\isachardot}{\kern0pt}gml{\isacharunderscore}{\kern0pt}ok}\ \isavar{sS}\ \isavar{sMem}\ \isavar{W}\ \isavar{ent}\ \isavar{cT}\ \isavar{gU}\ \isavar{gBase}\ \isavar{{\isasymDelta}}\ \isavar{{\isasymtau}}\ {\isacharparenleft}{\kern0pt}\isavar{A}\ {\isacharhash}{\kern0pt}\ \isavar{{\isasymGamma}}{\isacharparenright}{\kern0pt}{\isasymrbrakk}\ {\isasymLongrightarrow}\ \isavar{ent}\ \isavar{{\isasymDelta}}\ {\isacharparenleft}{\kern0pt}\isavar{sS}\ {\isacharparenleft}{\kern0pt}\isavar{{\isasymtau}}\ {\isadigit{0}}{\isacharparenright}{\kern0pt}{\isacharparenright}{\kern0pt}\isasep\isanewline%
}%
\SNIP{Hybrids-Paper-Statements:thm:gml-ok-hd+2-2}{%
{\isasymlbrakk}\isaconst{gml{\isacharunderscore}{\kern0pt}jsig}\ \isavar{sS}\ \isavar{sEq}\ \isavar{sMem}\ \isavar{sAll}\ \isavar{W}\ \isavar{HS}\ \isavar{ent}\ \isavar{cT}\ \isavar{cO}\ \isavar{jsT}\ \isavar{jsO}\ \isavar{jV}\ \isavar{jlT}\ \isavar{jlO}\ \isavar{jiT}\ \isavar{jiO}\ \isavar{ji{\isadigit{2}}O}\ \isavar{gU}{\isacharsemicolon}{\kern0pt}\ \isaconst{gml{\isacharunderscore}{\kern0pt}jsig{\isachardot}{\kern0pt}gml{\isacharunderscore}{\kern0pt}ok}\ \isavar{sS}\ \isavar{sMem}\ \isavar{W}\ \isavar{ent}\ \isavar{cT}\ \isavar{gU}\ \isavar{gBase}\ \isavar{{\isasymDelta}}\ \isavar{{\isasymtau}}\ {\isacharparenleft}{\kern0pt}\isavar{A}\ {\isacharhash}{\kern0pt}\ \isavar{{\isasymGamma}}{\isacharparenright}{\kern0pt}{\isasymrbrakk}\ {\isasymLongrightarrow}\ \isavar{ent}\ \isavar{{\isasymDelta}}\ {\isacharparenleft}{\kern0pt}\isavar{sMem}\ {\isacharparenleft}{\kern0pt}\isavar{{\isasymtau}}\ {\isadigit{0}}{\isacharparenright}{\kern0pt}\ {\isacharparenleft}{\kern0pt}\isavar{cT}\ {\isacharparenleft}{\kern0pt}{\isasymlambda}\isabound{i}{\isachardot}{\kern0pt}\ \isavar{{\isasymtau}}\ {\isacharparenleft}{\kern0pt}\isaconst{Suc}\ \isabound{i}{\isacharparenright}{\kern0pt}{\isacharparenright}{\kern0pt}\ \isavar{gU}\ \isavar{A}{\isacharparenright}{\kern0pt}{\isacharparenright}{\kern0pt}}%
}%
\SNIP{Hybrids-Paper-Statements:thm:gml-ok-inst+2-0}{%
\isakeywordONE{thm}\isamarkupfalse%
\ gml{\isacharunderscore}{\kern0pt}ok{\isacharunderscore}{\kern0pt}inst%
\isanewline%
}%
\SNIP{Hybrids-Paper-Statements:thm:gml-ok-inst+2-1}{%
\isa{{\isasymlbrakk}\isaconst{gml{\isacharunderscore}{\kern0pt}jsig}\ \isavar{sS}\ \isavar{sEq}\ \isavar{sMem}\ \isavar{sAll}\ \isavar{W}\ \isavar{HS}\ \isavar{ent}\ \isavar{cT}\ \isavar{cO}\ \isavar{jsT}\ \isavar{jsO}\ \isavar{jV}\ \isavar{jlT}\ \isavar{jlO}\ \isavar{jiT}\ \isavar{jiO}\ \isavar{ji{\isadigit{2}}O}\ \isavar{gU}{\isacharsemicolon}{\kern0pt}\ \isaconst{gml{\isacharunderscore}{\kern0pt}jsig{\isachardot}{\kern0pt}gml{\isacharunderscore}{\kern0pt}El}\ \isavar{sS}\ \isavar{sMem}\ \isavar{W}\ \isavar{ent}\ \isavar{cT}\ \isavar{cO}\ \isavar{gU}\ \isavar{gBase}\ \isavar{{\isasymGamma}}\ \isavar{a}\ \isavar{A}{\isacharsemicolon}{\kern0pt}\ \isaconst{gml{\isacharunderscore}{\kern0pt}jsig{\isachardot}{\kern0pt}gml{\isacharunderscore}{\kern0pt}ok}\ \isavar{sS}\ \isavar{sMem}\ \isavar{W}\ \isavar{ent}\ \isavar{cT}\ \isavar{gU}\ \isavar{gBase}\ \isavar{{\isasymDelta}}\ \isavar{{\isasymtau}}\ \isavar{{\isasymGamma}}{\isasymrbrakk}\ {\isasymLongrightarrow}\ \isaconst{gml{\isacharunderscore}{\kern0pt}jsig{\isachardot}{\kern0pt}gml{\isacharunderscore}{\kern0pt}ok}\ \isavar{sS}\ \isavar{sMem}\ \isavar{W}\ \isavar{ent}\ \isavar{cT}\ \isavar{gU}\ \isavar{gBase}\ \isavar{{\isasymDelta}}\ {\isacharparenleft}{\kern0pt}\isaconst{case{\isacharunderscore}{\kern0pt}nat}\ {\isacharparenleft}{\kern0pt}\isavar{cO}\ \isavar{{\isasymtau}}\ \isavar{gU}\ \isavar{a}{\isacharparenright}{\kern0pt}\ \isavar{{\isasymtau}}{\isacharparenright}{\kern0pt}\ {\isacharparenleft}{\kern0pt}\isavar{A}\ {\isacharhash}{\kern0pt}\ \isavar{{\isasymGamma}}{\isacharparenright}{\kern0pt}}%
}%
\SNIP{Hybrids-Paper-Statements:thm:gml-ok-tl+2-0}{%
\isakeywordONE{thm}\isamarkupfalse%
\ gml{\isacharunderscore}{\kern0pt}ok{\isacharunderscore}{\kern0pt}tl%
\isanewline%
}%
\SNIP{Hybrids-Paper-Statements:thm:gml-ok-tl+2-1}{%
\isa{{\isasymlbrakk}\isaconst{gml{\isacharunderscore}{\kern0pt}jsig}\ \isavar{sS}\ \isavar{sEq}\ \isavar{sMem}\ \isavar{sAll}\ \isavar{W}\ \isavar{HS}\ \isavar{ent}\ \isavar{cT}\ \isavar{cO}\ \isavar{jsT}\ \isavar{jsO}\ \isavar{jV}\ \isavar{jlT}\ \isavar{jlO}\ \isavar{jiT}\ \isavar{jiO}\ \isavar{ji{\isadigit{2}}O}\ \isavar{gU}{\isacharsemicolon}{\kern0pt}\ \isaconst{gml{\isacharunderscore}{\kern0pt}jsig{\isachardot}{\kern0pt}gml{\isacharunderscore}{\kern0pt}ok}\ \isavar{sS}\ \isavar{sMem}\ \isavar{W}\ \isavar{ent}\ \isavar{cT}\ \isavar{gU}\ \isavar{gBase}\ \isavar{{\isasymDelta}}\ \isavar{{\isasymtau}}\ {\isacharparenleft}{\kern0pt}\isavar{A}\ {\isacharhash}{\kern0pt}\ \isavar{{\isasymGamma}}{\isacharparenright}{\kern0pt}{\isasymrbrakk}\ {\isasymLongrightarrow}\ \isaconst{gml{\isacharunderscore}{\kern0pt}jsig{\isachardot}{\kern0pt}gml{\isacharunderscore}{\kern0pt}ok}\ \isavar{sS}\ \isavar{sMem}\ \isavar{W}\ \isavar{ent}\ \isavar{cT}\ \isavar{gU}\ \isavar{gBase}\ \isavar{{\isasymDelta}}\ {\isacharparenleft}{\kern0pt}{\isasymlambda}\isabound{i}{\isachardot}{\kern0pt}\ \isavar{{\isasymtau}}\ {\isacharparenleft}{\kern0pt}\isaconst{Suc}\ \isabound{i}{\isacharparenright}{\kern0pt}{\isacharparenright}{\kern0pt}\ \isavar{{\isasymGamma}}}%
}%
\SNIP{Hybrids-Paper-Statements:thm:gml-s-eqMorEl+2-0}{%
\isakeywordONE{thm}\isamarkupfalse%
\ gml{\isacharunderscore}{\kern0pt}s{\isacharunderscore}{\kern0pt}eqMorEl%
\isanewline%
}%
\SNIP{Hybrids-Paper-Statements:thm:gml-s-eqMorEl+2-1}{%
\isa{{\isasymlbrakk}\isaconst{gml{\isacharunderscore}{\kern0pt}jsig}\ \isavar{sS}\ \isavar{sEq}\ \isavar{sMem}\ \isavar{sAll}\ \isavar{W}\ \isavar{HS}\ \isavar{ent}\ \isavar{cT}\ \isavar{cO}\ \isavar{jsT}\ \isavar{jsO}\ \isavar{jV}\ \isavar{jlT}\ \isavar{jlO}\ \isavar{jiT}\ \isavar{jiO}\ \isavar{ji{\isadigit{2}}O}\ \isavar{gU}{\isacharsemicolon}{\kern0pt}\ \isaconst{gml{\isacharunderscore}{\kern0pt}jsig{\isachardot}{\kern0pt}gml{\isacharunderscore}{\kern0pt}El}\ \isavar{sS}\ \isavar{sMem}\ \isavar{W}\ \isavar{ent}\ \isavar{cT}\ \isavar{cO}\ \isavar{gU}\ \isavar{gBase}\ \isavar{{\isasymGamma}}\ \isavar{b}\ \isavar{B}{\isacharsemicolon}{\kern0pt}\ \isavar{k}\ {\isasymle}\ \isaconst{length}\ \isavar{{\isasymGamma}}{\isacharsemicolon}{\kern0pt}\ \isaconst{gml{\isacharunderscore}{\kern0pt}jsig{\isachardot}{\kern0pt}gml{\isacharunderscore}{\kern0pt}Mor}\ \isavar{sS}\ \isavar{sMem}\ \isavar{W}\ \isavar{ent}\ \isavar{cT}\ \isavar{cO}\ \isavar{gU}\ \isavar{gBase}\ \isavar{{\isasymDelta}}\ {\isacharparenleft}{\kern0pt}{\isasymlambda}\isabound{i}{\isachardot}{\kern0pt}\ \isavar{{\isasymsigma}}\ {\isacharparenleft}{\kern0pt}\isavar{k}\ {\isacharplus}{\kern0pt}\ \isabound{i}{\isacharparenright}{\kern0pt}{\isacharparenright}{\kern0pt}\ {\isacharparenleft}{\kern0pt}\isaconst{drop}\ \isavar{k}\ \isavar{{\isasymGamma}}{\isacharparenright}{\kern0pt}{\isacharsemicolon}{\kern0pt}\ {\isasymAnd}\isabound{i}{\isachardot}{\kern0pt}\ \isaconst{Suc}\ \isabound{i}\ {\isacharless}{\kern0pt}\ \isavar{k}\ {\isasymLongrightarrow}\ \isaconst{gml{\isacharunderscore}{\kern0pt}jsig{\isachardot}{\kern0pt}gml{\isacharunderscore}{\kern0pt}Ty}\ \isavar{sS}\ \isavar{sMem}\ \isavar{W}\ \isavar{ent}\ \isavar{cT}\ \isavar{gU}\ \isavar{gBase}\ {\isacharparenleft}{\kern0pt}\isaconst{drop}\ {\isacharparenleft}{\kern0pt}\isaconst{Suc}\ \isabound{i}{\isacharparenright}{\kern0pt}\ \isavar{{\isasymGamma}}{\isacharparenright}{\kern0pt}\ {\isacharparenleft}{\kern0pt}\isavar{{\isasymGamma}}\ {\isacharbang}{\kern0pt}\ \isabound{i}{\isacharparenright}{\kern0pt}{\isacharsemicolon}{\kern0pt}\ {\isasymAnd}\isabound{i}{\isachardot}{\kern0pt}\ \isabound{i}\ {\isacharless}{\kern0pt}\ \isavar{k}\ {\isasymLongrightarrow}\ \isaconst{gml{\isacharunderscore}{\kern0pt}jsig{\isachardot}{\kern0pt}gml{\isacharunderscore}{\kern0pt}ElEq}\ \isavar{sS}\ \isavar{sEq}\ \isavar{sMem}\ \isavar{W}\ \isavar{ent}\ \isavar{cT}\ \isavar{cO}\ \isavar{gU}\ \isavar{gBase}\ \isavar{{\isasymDelta}}\ {\isacharparenleft}{\kern0pt}\isavar{{\isasymsigma}}\ \isabound{i}{\isacharparenright}{\kern0pt}\ {\isacharparenleft}{\kern0pt}\isavar{{\isasymsigma}{\isacharprime}{\kern0pt}}\ \isabound{i}{\isacharparenright}{\kern0pt}\ {\isacharparenleft}{\kern0pt}\isavar{jsT}\ {\isacharparenleft}{\kern0pt}{\isasymlambda}\isabound{j}{\isachardot}{\kern0pt}\ \isavar{{\isasymsigma}}\ {\isacharparenleft}{\kern0pt}\isaconst{Suc}\ {\isacharparenleft}{\kern0pt}\isabound{i}\ {\isacharplus}{\kern0pt}\ \isabound{j}{\isacharparenright}{\kern0pt}{\isacharparenright}{\kern0pt}{\isacharparenright}{\kern0pt}\ {\isacharparenleft}{\kern0pt}\isavar{{\isasymGamma}}\ {\isacharbang}{\kern0pt}\ \isabound{i}{\isacharparenright}{\kern0pt}{\isacharparenright}{\kern0pt}{\isacharsemicolon}{\kern0pt}\ {\isasymAnd}\isabound{i}{\isachardot}{\kern0pt}\ \isavar{k}\ {\isasymle}\ \isabound{i}\ {\isasymLongrightarrow}\ \isavar{{\isasymsigma}{\isacharprime}{\kern0pt}}\ \isabound{i}\ {\isacharequal}{\kern0pt}\ \isavar{{\isasymsigma}}\ \isabound{i}{\isasymrbrakk}\ {\isasymLongrightarrow}\ \isaconst{gml{\isacharunderscore}{\kern0pt}jsig{\isachardot}{\kern0pt}gml{\isacharunderscore}{\kern0pt}ElEq}\ \isavar{sS}\ \isavar{sEq}\ \isavar{sMem}\ \isavar{W}\ \isavar{ent}\ \isavar{cT}\ \isavar{cO}\ \isavar{gU}\ \isavar{gBase}\ \isavar{{\isasymDelta}}\ {\isacharparenleft}{\kern0pt}\isavar{jsO}\ \isavar{{\isasymsigma}}\ \isavar{b}{\isacharparenright}{\kern0pt}\ {\isacharparenleft}{\kern0pt}\isavar{jsO}\ \isavar{{\isasymsigma}{\isacharprime}{\kern0pt}}\ \isavar{b}{\isacharparenright}{\kern0pt}\ {\isacharparenleft}{\kern0pt}\isavar{jsT}\ \isavar{{\isasymsigma}}\ \isavar{B}{\isacharparenright}{\kern0pt}}%
}%
\SNIP{Hybrids-Paper-Statements:thm:gml-s-hyp+2-0}{%
\isakeywordONE{thm}\isamarkupfalse%
\ gml{\isacharunderscore}{\kern0pt}s{\isacharunderscore}{\kern0pt}hyp%
\isanewline%
}%
\SNIP{Hybrids-Paper-Statements:thm:gml-s-hyp+2-1}{%
\isa{{\isasymlbrakk}\isaconst{gml{\isacharunderscore}{\kern0pt}jsig}\ \isavar{sS}\ \isavar{sEq}\ \isavar{sMem}\ \isavar{sAll}\ \isavar{W}\ \isavar{HS}\ \isavar{ent}\ \isavar{cT}\ \isavar{cO}\ \isavar{jsT}\ \isavar{jsO}\ \isavar{jV}\ \isavar{jlT}\ \isavar{jlO}\ \isavar{jiT}\ \isavar{jiO}\ \isavar{ji{\isadigit{2}}O}\ \isavar{gU}{\isacharsemicolon}{\kern0pt}\ \isaconst{gml{\isacharunderscore}{\kern0pt}jsig{\isachardot}{\kern0pt}gml{\isacharunderscore}{\kern0pt}Ty}\ \isavar{sS}\ \isavar{sMem}\ \isavar{W}\ \isavar{ent}\ \isavar{cT}\ \isavar{gU}\ \isavar{gBase}\ \isavar{{\isasymGamma}}\ \isavar{A}{\isasymrbrakk}\ {\isasymLongrightarrow}\ \isaconst{gml{\isacharunderscore}{\kern0pt}jsig{\isachardot}{\kern0pt}gml{\isacharunderscore}{\kern0pt}El}\ \isavar{sS}\ \isavar{sMem}\ \isavar{W}\ \isavar{ent}\ \isavar{cT}\ \isavar{cO}\ \isavar{gU}\ \isavar{gBase}\ {\isacharparenleft}{\kern0pt}\isavar{A}\ {\isacharhash}{\kern0pt}\ \isavar{{\isasymGamma}}{\isacharparenright}{\kern0pt}\ {\isacharparenleft}{\kern0pt}\isavar{jV}\ {\isadigit{0}}{\isacharparenright}{\kern0pt}\ {\isacharparenleft}{\kern0pt}\isavar{jlT}\ \isavar{A}{\isacharparenright}{\kern0pt}}%
}%
\SNIP{Hybrids-Paper-Statements:context:gml-fall+1-0}{%
\isakeywordONE{context}\isamarkupfalse%
\ gml{\isacharunderscore}{\kern0pt}fall%
}%
\SNIP{Hybrids-Paper-Statements:thm:gml-interp+1-0}{%
\isakeywordONE{thm}\isamarkupfalse%
\ gml{\isacharunderscore}{\kern0pt}interp%
\isanewline%
}%
\SNIP{Hybrids-Paper-Statements:thm:gml-interp+1-1}{%
\isa{{\isasymlbrakk}\isaconst{gml{\isacharunderscore}{\kern0pt}fall}\ \isavar{sS}\ \isavar{sEq}\ \isavar{sMem}\ \isavar{sAll}\ \isavar{W}\ \isavar{HS}\ \isavar{ent}\ \isavar{gPi}\ \isavar{gSig}\ \isavar{gPlus}\ \isavar{gId}\ \isavar{gFin}\ \isavar{gNat}\ \isavar{gLam}\ \isavar{gApp}\ \isavar{gPair}\ \isavar{gSpl}\ \isavar{gInl}\ \isavar{gInr}\ \isavar{gCase}\ \isavar{gRefl}\ \isavar{gFinEl}\ \isavar{gFinRec}\ \isavar{gZero}\ \isavar{gSuc}\ \isavar{gRec}{\isacharsemicolon}{\kern0pt}\ \isaconst{gml{\isacharunderscore}{\kern0pt}derF}\ \isavar{n}\ \isavar{J}{\isasymrbrakk}\ {\isasymLongrightarrow}\ \isaconst{gml{\isacharunderscore}{\kern0pt}rules{\isacharunderscore}{\kern0pt}fin{\isachardot}{\kern0pt}gml{\isacharunderscore}{\kern0pt}holds}\ {\isacharparenleft}{\kern0pt}\isaconst{gml{\isacharunderscore}{\kern0pt}jsig{\isachardot}{\kern0pt}gml{\isacharunderscore}{\kern0pt}Ty}\ \isavar{sS}\ \isavar{sMem}\ \isavar{W}\ \isavar{ent}\ {\isacharparenleft}{\kern0pt}{\isasymlambda}\isabound{{\isasymtau}}\ \isabound{u}\ \isabound{A}{\isachardot}{\kern0pt}\ \isabound{{\isasymtau}}\ {\isasymdownharpoonleft}\ \isaconst{gml{\isacharunderscore}{\kern0pt}fsig{\isachardot}{\kern0pt}gml{\isacharunderscore}{\kern0pt}tT}\ \isavar{gPi}\ \isavar{gSig}\ \isavar{gPlus}\ \isavar{gId}\ \isavar{gFin}\ \isavar{gNat}\ \isavar{gLam}\ \isavar{gApp}\ \isavar{gPair}\ \isavar{gSpl}\ \isavar{gInl}\ \isavar{gInr}\ \isavar{gCase}\ \isavar{gRefl}\ \isavar{gFinEl}\ \isavar{gFinRec}\ \isavar{gZero}\ \isavar{gSuc}\ \isavar{gRec}\ \isabound{A}{\isacharparenright}{\kern0pt}\ \isavar{gNat}\ \isavar{gBase}{\isacharparenright}{\kern0pt}\ {\isacharparenleft}{\kern0pt}\isaconst{gml{\isacharunderscore}{\kern0pt}jsig{\isachardot}{\kern0pt}gml{\isacharunderscore}{\kern0pt}TyEq}\ \isavar{sS}\ \isavar{sEq}\ \isavar{sMem}\ \isavar{W}\ \isavar{ent}\ {\isacharparenleft}{\kern0pt}{\isasymlambda}\isabound{{\isasymtau}}\ \isabound{u}\ \isabound{A}{\isachardot}{\kern0pt}\ \isabound{{\isasymtau}}\ {\isasymdownharpoonleft}\ \isaconst{gml{\isacharunderscore}{\kern0pt}fsig{\isachardot}{\kern0pt}gml{\isacharunderscore}{\kern0pt}tT}\ \isavar{gPi}\ \isavar{gSig}\ \isavar{gPlus}\ \isavar{gId}\ \isavar{gFin}\ \isavar{gNat}\ \isavar{gLam}\ \isavar{gApp}\ \isavar{gPair}\ \isavar{gSpl}\ \isavar{gInl}\ \isavar{gInr}\ \isavar{gCase}\ \isavar{gRefl}\ \isavar{gFinEl}\ \isavar{gFinRec}\ \isavar{gZero}\ \isavar{gSuc}\ \isavar{gRec}\ \isabound{A}{\isacharparenright}{\kern0pt}\ \isavar{gNat}\ \isavar{gBase}{\isacharparenright}{\kern0pt}\ {\isacharparenleft}{\kern0pt}\isaconst{gml{\isacharunderscore}{\kern0pt}jsig{\isachardot}{\kern0pt}gml{\isacharunderscore}{\kern0pt}El}\ \isavar{sS}\ \isavar{sMem}\ \isavar{W}\ \isavar{ent}\ {\isacharparenleft}{\kern0pt}{\isasymlambda}\isabound{{\isasymtau}}\ \isabound{u}\ \isabound{A}{\isachardot}{\kern0pt}\ \isabound{{\isasymtau}}\ {\isasymdownharpoonleft}\ \isaconst{gml{\isacharunderscore}{\kern0pt}fsig{\isachardot}{\kern0pt}gml{\isacharunderscore}{\kern0pt}tT}\ \isavar{gPi}\ \isavar{gSig}\ \isavar{gPlus}\ \isavar{gId}\ \isavar{gFin}\ \isavar{gNat}\ \isavar{gLam}\ \isavar{gApp}\ \isavar{gPair}\ \isavar{gSpl}\ \isavar{gInl}\ \isavar{gInr}\ \isavar{gCase}\ \isavar{gRefl}\ \isavar{gFinEl}\ \isavar{gFinRec}\ \isavar{gZero}\ \isavar{gSuc}\ \isavar{gRec}\ \isabound{A}{\isacharparenright}{\kern0pt}\ {\isacharparenleft}{\kern0pt}{\isasymlambda}\isabound{{\isasymtau}}\ \isabound{u}\ \isabound{a}{\isachardot}{\kern0pt}\ \isabound{{\isasymtau}}\ {\isasymdownharpoonleft}\ \isaconst{gml{\isacharunderscore}{\kern0pt}fsig{\isachardot}{\kern0pt}gml{\isacharunderscore}{\kern0pt}tO}\ \isavar{gPi}\ \isavar{gSig}\ \isavar{gPlus}\ \isavar{gId}\ \isavar{gFin}\ \isavar{gNat}\ \isavar{gLam}\ \isavar{gApp}\ \isavar{gPair}\ \isavar{gSpl}\ \isavar{gInl}\ \isavar{gInr}\ \isavar{gCase}\ \isavar{gRefl}\ \isavar{gFinEl}\ \isavar{gFinRec}\ \isavar{gZero}\ \isavar{gSuc}\ \isavar{gRec}\ \isabound{a}{\isacharparenright}{\kern0pt}\ \isavar{gNat}\ \isavar{gBase}{\isacharparenright}{\kern0pt}\ {\isacharparenleft}{\kern0pt}\isaconst{gml{\isacharunderscore}{\kern0pt}jsig{\isachardot}{\kern0pt}gml{\isacharunderscore}{\kern0pt}ElEq}\ \isavar{sS}\ \isavar{sEq}\ \isavar{sMem}\ \isavar{W}\ \isavar{ent}\ {\isacharparenleft}{\kern0pt}{\isasymlambda}\isabound{{\isasymtau}}\ \isabound{u}\ \isabound{A}{\isachardot}{\kern0pt}\ \isabound{{\isasymtau}}\ {\isasymdownharpoonleft}\ \isaconst{gml{\isacharunderscore}{\kern0pt}fsig{\isachardot}{\kern0pt}gml{\isacharunderscore}{\kern0pt}tT}\ \isavar{gPi}\ \isavar{gSig}\ \isavar{gPlus}\ \isavar{gId}\ \isavar{gFin}\ \isavar{gNat}\ \isavar{gLam}\ \isavar{gApp}\ \isavar{gPair}\ \isavar{gSpl}\ \isavar{gInl}\ \isavar{gInr}\ \isavar{gCase}\ \isavar{gRefl}\ \isavar{gFinEl}\ \isavar{gFinRec}\ \isavar{gZero}\ \isavar{gSuc}\ \isavar{gRec}\ \isabound{A}{\isacharparenright}{\kern0pt}\ {\isacharparenleft}{\kern0pt}{\isasymlambda}\isabound{{\isasymtau}}\ \isabound{u}\ \isabound{a}{\isachardot}{\kern0pt}\ \isabound{{\isasymtau}}\ {\isasymdownharpoonleft}\ \isaconst{gml{\isacharunderscore}{\kern0pt}fsig{\isachardot}{\kern0pt}gml{\isacharunderscore}{\kern0pt}tO}\ \isavar{gPi}\ \isavar{gSig}\ \isavar{gPlus}\ \isavar{gId}\ \isavar{gFin}\ \isavar{gNat}\ \isavar{gLam}\ \isavar{gApp}\ \isavar{gPair}\ \isavar{gSpl}\ \isavar{gInl}\ \isavar{gInr}\ \isavar{gCase}\ \isavar{gRefl}\ \isavar{gFinEl}\ \isavar{gFinRec}\ \isavar{gZero}\ \isavar{gSuc}\ \isavar{gRec}\ \isabound{a}{\isacharparenright}{\kern0pt}\ \isavar{gNat}\ \isavar{gBase}{\isacharparenright}{\kern0pt}\ {\isacharparenleft}{\kern0pt}\isaconst{gml{\isacharunderscore}{\kern0pt}jsig{\isachardot}{\kern0pt}gml{\isacharunderscore}{\kern0pt}Mor}\ \isavar{sS}\ \isavar{sMem}\ \isavar{W}\ \isavar{ent}\ {\isacharparenleft}{\kern0pt}{\isasymlambda}\isabound{{\isasymtau}}\ \isabound{u}\ \isabound{A}{\isachardot}{\kern0pt}\ \isabound{{\isasymtau}}\ {\isasymdownharpoonleft}\ \isaconst{gml{\isacharunderscore}{\kern0pt}fsig{\isachardot}{\kern0pt}gml{\isacharunderscore}{\kern0pt}tT}\ \isavar{gPi}\ \isavar{gSig}\ \isavar{gPlus}\ \isavar{gId}\ \isavar{gFin}\ \isavar{gNat}\ \isavar{gLam}\ \isavar{gApp}\ \isavar{gPair}\ \isavar{gSpl}\ \isavar{gInl}\ \isavar{gInr}\ \isavar{gCase}\ \isavar{gRefl}\ \isavar{gFinEl}\ \isavar{gFinRec}\ \isavar{gZero}\ \isavar{gSuc}\ \isavar{gRec}\ \isabound{A}{\isacharparenright}{\kern0pt}\ {\isacharparenleft}{\kern0pt}{\isasymlambda}\isabound{{\isasymtau}}\ \isabound{u}\ \isabound{a}{\isachardot}{\kern0pt}\ \isabound{{\isasymtau}}\ {\isasymdownharpoonleft}\ \isaconst{gml{\isacharunderscore}{\kern0pt}fsig{\isachardot}{\kern0pt}gml{\isacharunderscore}{\kern0pt}tO}\ \isavar{gPi}\ \isavar{gSig}\ \isavar{gPlus}\ \isavar{gId}\ \isavar{gFin}\ \isavar{gNat}\ \isavar{gLam}\ \isavar{gApp}\ \isavar{gPair}\ \isavar{gSpl}\ \isavar{gInl}\ \isavar{gInr}\ \isavar{gCase}\ \isavar{gRefl}\ \isavar{gFinEl}\ \isavar{gFinRec}\ \isavar{gZero}\ \isavar{gSuc}\ \isavar{gRec}\ \isabound{a}{\isacharparenright}{\kern0pt}\ \isavar{gNat}\ \isavar{gBase}{\isacharparenright}{\kern0pt}\ \isavar{J}}%
}%
\SNIP{Hybrids-Paper-Statements:thm:gml-interp-ElEq-closed+1-0}{%
\isakeywordONE{thm}\isamarkupfalse%
\ gml{\isacharunderscore}{\kern0pt}interp{\isacharunderscore}{\kern0pt}ElEq{\isacharunderscore}{\kern0pt}closed%
\isanewline%
}%
\SNIP{Hybrids-Paper-Statements:thm:gml-interp-ElEq-closed+1-1}{%
\isa{{\isasymlbrakk}\isaconst{gml{\isacharunderscore}{\kern0pt}fall}\ \isavar{sS}\ \isavar{sEq}\ \isavar{sMem}\ \isavar{sAll}\ \isavar{W}\ \isavar{HS}\ \isavar{ent}\ \isavar{gPi}\ \isavar{gSig}\ \isavar{gPlus}\ \isavar{gId}\ \isavar{gFin}\ \isavar{gNat}\ \isavar{gLam}\ \isavar{gApp}\ \isavar{gPair}\ \isavar{gSpl}\ \isavar{gInl}\ \isavar{gInr}\ \isavar{gCase}\ \isavar{gRefl}\ \isavar{gFinEl}\ \isavar{gFinRec}\ \isavar{gZero}\ \isavar{gSuc}\ \isavar{gRec}{\isacharsemicolon}{\kern0pt}\ \isaconst{gml{\isacharunderscore}{\kern0pt}der}\ {\isacharparenleft}{\kern0pt}\isaconst{JElEq}\ {\isacharbrackleft}{\kern0pt}{\isacharbrackright}{\kern0pt}\ \isavar{a}\ \isavar{b}\ \isavar{A}{\isacharparenright}{\kern0pt}{\isacharsemicolon}{\kern0pt}\ \isaconst{wfcW}\ \isavar{W}\ \isavar{{\isasymDelta}}{\isacharsemicolon}{\kern0pt}\ {\isasymAnd}\isabound{{\isasymphi}}{\isachardot}{\kern0pt}\ \isavar{ent}\ \isavar{gBase}\ \isabound{{\isasymphi}}\ {\isasymLongrightarrow}\ \isavar{ent}\ \isavar{{\isasymDelta}}\ \isabound{{\isasymphi}}{\isasymrbrakk}\ {\isasymLongrightarrow}\ \isavar{ent}\ \isavar{{\isasymDelta}}\ {\isacharparenleft}{\kern0pt}\isavar{sEq}\ {\isacharparenleft}{\kern0pt}\isaconst{gml{\isacharunderscore}{\kern0pt}fsig{\isachardot}{\kern0pt}gml{\isacharunderscore}{\kern0pt}tO}\ \isavar{gPi}\ \isavar{gSig}\ \isavar{gPlus}\ \isavar{gId}\ \isavar{gFin}\ \isavar{gNat}\ \isavar{gLam}\ \isavar{gApp}\ \isavar{gPair}\ \isavar{gSpl}\ \isavar{gInl}\ \isavar{gInr}\ \isavar{gCase}\ \isavar{gRefl}\ \isavar{gFinEl}\ \isavar{gFinRec}\ \isavar{gZero}\ \isavar{gSuc}\ \isavar{gRec}\ \isavar{a}{\isacharparenright}{\kern0pt}\ {\isacharparenleft}{\kern0pt}\isaconst{gml{\isacharunderscore}{\kern0pt}fsig{\isachardot}{\kern0pt}gml{\isacharunderscore}{\kern0pt}tO}\ \isavar{gPi}\ \isavar{gSig}\ \isavar{gPlus}\ \isavar{gId}\ \isavar{gFin}\ \isavar{gNat}\ \isavar{gLam}\ \isavar{gApp}\ \isavar{gPair}\ \isavar{gSpl}\ \isavar{gInl}\ \isavar{gInr}\ \isavar{gCase}\ \isavar{gRefl}\ \isavar{gFinEl}\ \isavar{gFinRec}\ \isavar{gZero}\ \isavar{gSuc}\ \isavar{gRec}\ \isavar{b}{\isacharparenright}{\kern0pt}{\isacharparenright}{\kern0pt}}%
}%
\SNIP{Hybrids-Paper-Statements:thm:gml-interp-El-closed+1-0}{%
\isakeywordONE{thm}\isamarkupfalse%
\ gml{\isacharunderscore}{\kern0pt}interp{\isacharunderscore}{\kern0pt}El{\isacharunderscore}{\kern0pt}closed%
\isanewline%
}%
\SNIP{Hybrids-Paper-Statements:thm:gml-interp-El-closed+1-1}{%
\isa{{\isasymlbrakk}\isaconst{gml{\isacharunderscore}{\kern0pt}fall}\ \isavar{sS}\ \isavar{sEq}\ \isavar{sMem}\ \isavar{sAll}\ \isavar{W}\ \isavar{HS}\ \isavar{ent}\ \isavar{gPi}\ \isavar{gSig}\ \isavar{gPlus}\ \isavar{gId}\ \isavar{gFin}\ \isavar{gNat}\ \isavar{gLam}\ \isavar{gApp}\ \isavar{gPair}\ \isavar{gSpl}\ \isavar{gInl}\ \isavar{gInr}\ \isavar{gCase}\ \isavar{gRefl}\ \isavar{gFinEl}\ \isavar{gFinRec}\ \isavar{gZero}\ \isavar{gSuc}\ \isavar{gRec}{\isacharsemicolon}{\kern0pt}\ \isaconst{gml{\isacharunderscore}{\kern0pt}der}\ {\isacharparenleft}{\kern0pt}\isaconst{JEl}\ {\isacharbrackleft}{\kern0pt}{\isacharbrackright}{\kern0pt}\ \isavar{a}\ \isavar{A}{\isacharparenright}{\kern0pt}{\isacharsemicolon}{\kern0pt}\ \isaconst{wfcW}\ \isavar{W}\ \isavar{{\isasymDelta}}{\isacharsemicolon}{\kern0pt}\ {\isasymAnd}\isabound{{\isasymphi}}{\isachardot}{\kern0pt}\ \isavar{ent}\ \isavar{gBase}\ \isabound{{\isasymphi}}\ {\isasymLongrightarrow}\ \isavar{ent}\ \isavar{{\isasymDelta}}\ \isabound{{\isasymphi}}{\isasymrbrakk}\ {\isasymLongrightarrow}\ \isavar{ent}\ \isavar{{\isasymDelta}}\ {\isacharparenleft}{\kern0pt}\isavar{sS}\ {\isacharparenleft}{\kern0pt}\isaconst{gml{\isacharunderscore}{\kern0pt}fsig{\isachardot}{\kern0pt}gml{\isacharunderscore}{\kern0pt}tT}\ \isavar{gPi}\ \isavar{gSig}\ \isavar{gPlus}\ \isavar{gId}\ \isavar{gFin}\ \isavar{gNat}\ \isavar{gLam}\ \isavar{gApp}\ \isavar{gPair}\ \isavar{gSpl}\ \isavar{gInl}\ \isavar{gInr}\ \isavar{gCase}\ \isavar{gRefl}\ \isavar{gFinEl}\ \isavar{gFinRec}\ \isavar{gZero}\ \isavar{gSuc}\ \isavar{gRec}\ \isavar{A}{\isacharparenright}{\kern0pt}{\isacharparenright}{\kern0pt}\isasep\isanewline%
}%
\SNIP{Hybrids-Paper-Statements:thm:gml-interp-El-closed+1-2}{%
{\isasymlbrakk}\isaconst{gml{\isacharunderscore}{\kern0pt}fall}\ \isavar{sS}\ \isavar{sEq}\ \isavar{sMem}\ \isavar{sAll}\ \isavar{W}\ \isavar{HS}\ \isavar{ent}\ \isavar{gPi}\ \isavar{gSig}\ \isavar{gPlus}\ \isavar{gId}\ \isavar{gFin}\ \isavar{gNat}\ \isavar{gLam}\ \isavar{gApp}\ \isavar{gPair}\ \isavar{gSpl}\ \isavar{gInl}\ \isavar{gInr}\ \isavar{gCase}\ \isavar{gRefl}\ \isavar{gFinEl}\ \isavar{gFinRec}\ \isavar{gZero}\ \isavar{gSuc}\ \isavar{gRec}{\isacharsemicolon}{\kern0pt}\ \isaconst{gml{\isacharunderscore}{\kern0pt}der}\ {\isacharparenleft}{\kern0pt}\isaconst{JEl}\ {\isacharbrackleft}{\kern0pt}{\isacharbrackright}{\kern0pt}\ \isavar{a}\ \isavar{A}{\isacharparenright}{\kern0pt}{\isacharsemicolon}{\kern0pt}\ \isaconst{wfcW}\ \isavar{W}\ \isavar{{\isasymDelta}}{\isacharsemicolon}{\kern0pt}\ {\isasymAnd}\isabound{{\isasymphi}}{\isachardot}{\kern0pt}\ \isavar{ent}\ \isavar{gBase}\ \isabound{{\isasymphi}}\ {\isasymLongrightarrow}\ \isavar{ent}\ \isavar{{\isasymDelta}}\ \isabound{{\isasymphi}}{\isasymrbrakk}\ {\isasymLongrightarrow}\ \isavar{ent}\ \isavar{{\isasymDelta}}\ {\isacharparenleft}{\kern0pt}\isavar{sMem}\ {\isacharparenleft}{\kern0pt}\isaconst{gml{\isacharunderscore}{\kern0pt}fsig{\isachardot}{\kern0pt}gml{\isacharunderscore}{\kern0pt}tO}\ \isavar{gPi}\ \isavar{gSig}\ \isavar{gPlus}\ \isavar{gId}\ \isavar{gFin}\ \isavar{gNat}\ \isavar{gLam}\ \isavar{gApp}\ \isavar{gPair}\ \isavar{gSpl}\ \isavar{gInl}\ \isavar{gInr}\ \isavar{gCase}\ \isavar{gRefl}\ \isavar{gFinEl}\ \isavar{gFinRec}\ \isavar{gZero}\ \isavar{gSuc}\ \isavar{gRec}\ \isavar{a}{\isacharparenright}{\kern0pt}\ {\isacharparenleft}{\kern0pt}\isaconst{gml{\isacharunderscore}{\kern0pt}fsig{\isachardot}{\kern0pt}gml{\isacharunderscore}{\kern0pt}tT}\ \isavar{gPi}\ \isavar{gSig}\ \isavar{gPlus}\ \isavar{gId}\ \isavar{gFin}\ \isavar{gNat}\ \isavar{gLam}\ \isavar{gApp}\ \isavar{gPair}\ \isavar{gSpl}\ \isavar{gInl}\ \isavar{gInr}\ \isavar{gCase}\ \isavar{gRefl}\ \isavar{gFinEl}\ \isavar{gFinRec}\ \isavar{gZero}\ \isavar{gSuc}\ \isavar{gRec}\ \isavar{A}{\isacharparenright}{\kern0pt}{\isacharparenright}{\kern0pt}}%
}%
\SNIP{Hybrids-Paper-Statements:context:gml-ffall+1-0}{%
\isakeywordONE{context}\isamarkupfalse%
\ gml{\isacharunderscore}{\kern0pt}ffall%
}%
\SNIP{Hybrids-Paper-Statements:thm:gml-interp-fin+1-0}{%
\isakeywordONE{thm}\isamarkupfalse%
\ gml{\isacharunderscore}{\kern0pt}interp{\isacharunderscore}{\kern0pt}fin%
\isanewline%
}%
\SNIP{Hybrids-Paper-Statements:thm:gml-interp-fin+1-1}{%
\isa{{\isasymlbrakk}\isaconst{gml{\isacharunderscore}{\kern0pt}ffall}\ \isavar{sS}\ \isavar{sEq}\ \isavar{sMem}\ \isavar{sAll}\ \isavar{W}\ \isavar{HS}\ \isavar{ent}\ \isavar{gPi}\ \isavar{gSig}\ \isavar{gPlus}\ \isavar{gId}\ \isavar{gFin}\ \isavar{gNat}\ \isavar{gLam}\ \isavar{gApp}\ \isavar{gPair}\ \isavar{gSpl}\ \isavar{gInl}\ \isavar{gInr}\ \isavar{gCase}\ \isavar{gRefl}\ \isavar{gFinEl}\ \isavar{gFinRec}\ \isavar{gZero}\ \isavar{gSuc}\ \isavar{gRec}{\isacharsemicolon}{\kern0pt}\ \isaconst{gml{\isacharunderscore}{\kern0pt}der{\isacharunderscore}{\kern0pt}fin}\ \isavar{J}{\isasymrbrakk}\ {\isasymLongrightarrow}\ \isaconst{gml{\isacharunderscore}{\kern0pt}rules{\isacharunderscore}{\kern0pt}fin{\isachardot}{\kern0pt}gml{\isacharunderscore}{\kern0pt}holds}\ {\isacharparenleft}{\kern0pt}\isaconst{gml{\isacharunderscore}{\kern0pt}jsig{\isachardot}{\kern0pt}gml{\isacharunderscore}{\kern0pt}Ty}\ \isavar{sS}\ \isavar{sMem}\ \isavar{W}\ \isavar{ent}\ {\isacharparenleft}{\kern0pt}{\isasymlambda}\isabound{{\isasymtau}}\ \isabound{u}\ \isabound{A}{\isachardot}{\kern0pt}\ \isabound{{\isasymtau}}\ {\isasymdownharpoonleft}\ \isaconst{gml{\isacharunderscore}{\kern0pt}fsig{\isachardot}{\kern0pt}gml{\isacharunderscore}{\kern0pt}tT}\ \isavar{gPi}\ \isavar{gSig}\ \isavar{gPlus}\ \isavar{gId}\ \isavar{gFin}\ \isavar{gNat}\ \isavar{gLam}\ \isavar{gApp}\ \isavar{gPair}\ \isavar{gSpl}\ \isavar{gInl}\ \isavar{gInr}\ \isavar{gCase}\ \isavar{gRefl}\ \isavar{gFinEl}\ \isavar{gFinRec}\ \isavar{gZero}\ \isavar{gSuc}\ \isavar{gRec}\ \isabound{A}{\isacharparenright}{\kern0pt}\ \isavar{gNat}\ \isavar{gBase}{\isacharparenright}{\kern0pt}\ {\isacharparenleft}{\kern0pt}\isaconst{gml{\isacharunderscore}{\kern0pt}jsig{\isachardot}{\kern0pt}gml{\isacharunderscore}{\kern0pt}TyEq}\ \isavar{sS}\ \isavar{sEq}\ \isavar{sMem}\ \isavar{W}\ \isavar{ent}\ {\isacharparenleft}{\kern0pt}{\isasymlambda}\isabound{{\isasymtau}}\ \isabound{u}\ \isabound{A}{\isachardot}{\kern0pt}\ \isabound{{\isasymtau}}\ {\isasymdownharpoonleft}\ \isaconst{gml{\isacharunderscore}{\kern0pt}fsig{\isachardot}{\kern0pt}gml{\isacharunderscore}{\kern0pt}tT}\ \isavar{gPi}\ \isavar{gSig}\ \isavar{gPlus}\ \isavar{gId}\ \isavar{gFin}\ \isavar{gNat}\ \isavar{gLam}\ \isavar{gApp}\ \isavar{gPair}\ \isavar{gSpl}\ \isavar{gInl}\ \isavar{gInr}\ \isavar{gCase}\ \isavar{gRefl}\ \isavar{gFinEl}\ \isavar{gFinRec}\ \isavar{gZero}\ \isavar{gSuc}\ \isavar{gRec}\ \isabound{A}{\isacharparenright}{\kern0pt}\ \isavar{gNat}\ \isavar{gBase}{\isacharparenright}{\kern0pt}\ {\isacharparenleft}{\kern0pt}\isaconst{gml{\isacharunderscore}{\kern0pt}jsig{\isachardot}{\kern0pt}gml{\isacharunderscore}{\kern0pt}El}\ \isavar{sS}\ \isavar{sMem}\ \isavar{W}\ \isavar{ent}\ {\isacharparenleft}{\kern0pt}{\isasymlambda}\isabound{{\isasymtau}}\ \isabound{u}\ \isabound{A}{\isachardot}{\kern0pt}\ \isabound{{\isasymtau}}\ {\isasymdownharpoonleft}\ \isaconst{gml{\isacharunderscore}{\kern0pt}fsig{\isachardot}{\kern0pt}gml{\isacharunderscore}{\kern0pt}tT}\ \isavar{gPi}\ \isavar{gSig}\ \isavar{gPlus}\ \isavar{gId}\ \isavar{gFin}\ \isavar{gNat}\ \isavar{gLam}\ \isavar{gApp}\ \isavar{gPair}\ \isavar{gSpl}\ \isavar{gInl}\ \isavar{gInr}\ \isavar{gCase}\ \isavar{gRefl}\ \isavar{gFinEl}\ \isavar{gFinRec}\ \isavar{gZero}\ \isavar{gSuc}\ \isavar{gRec}\ \isabound{A}{\isacharparenright}{\kern0pt}\ {\isacharparenleft}{\kern0pt}{\isasymlambda}\isabound{{\isasymtau}}\ \isabound{u}\ \isabound{a}{\isachardot}{\kern0pt}\ \isabound{{\isasymtau}}\ {\isasymdownharpoonleft}\ \isaconst{gml{\isacharunderscore}{\kern0pt}fsig{\isachardot}{\kern0pt}gml{\isacharunderscore}{\kern0pt}tO}\ \isavar{gPi}\ \isavar{gSig}\ \isavar{gPlus}\ \isavar{gId}\ \isavar{gFin}\ \isavar{gNat}\ \isavar{gLam}\ \isavar{gApp}\ \isavar{gPair}\ \isavar{gSpl}\ \isavar{gInl}\ \isavar{gInr}\ \isavar{gCase}\ \isavar{gRefl}\ \isavar{gFinEl}\ \isavar{gFinRec}\ \isavar{gZero}\ \isavar{gSuc}\ \isavar{gRec}\ \isabound{a}{\isacharparenright}{\kern0pt}\ \isavar{gNat}\ \isavar{gBase}{\isacharparenright}{\kern0pt}\ {\isacharparenleft}{\kern0pt}\isaconst{gml{\isacharunderscore}{\kern0pt}jsig{\isachardot}{\kern0pt}gml{\isacharunderscore}{\kern0pt}ElEq}\ \isavar{sS}\ \isavar{sEq}\ \isavar{sMem}\ \isavar{W}\ \isavar{ent}\ {\isacharparenleft}{\kern0pt}{\isasymlambda}\isabound{{\isasymtau}}\ \isabound{u}\ \isabound{A}{\isachardot}{\kern0pt}\ \isabound{{\isasymtau}}\ {\isasymdownharpoonleft}\ \isaconst{gml{\isacharunderscore}{\kern0pt}fsig{\isachardot}{\kern0pt}gml{\isacharunderscore}{\kern0pt}tT}\ \isavar{gPi}\ \isavar{gSig}\ \isavar{gPlus}\ \isavar{gId}\ \isavar{gFin}\ \isavar{gNat}\ \isavar{gLam}\ \isavar{gApp}\ \isavar{gPair}\ \isavar{gSpl}\ \isavar{gInl}\ \isavar{gInr}\ \isavar{gCase}\ \isavar{gRefl}\ \isavar{gFinEl}\ \isavar{gFinRec}\ \isavar{gZero}\ \isavar{gSuc}\ \isavar{gRec}\ \isabound{A}{\isacharparenright}{\kern0pt}\ {\isacharparenleft}{\kern0pt}{\isasymlambda}\isabound{{\isasymtau}}\ \isabound{u}\ \isabound{a}{\isachardot}{\kern0pt}\ \isabound{{\isasymtau}}\ {\isasymdownharpoonleft}\ \isaconst{gml{\isacharunderscore}{\kern0pt}fsig{\isachardot}{\kern0pt}gml{\isacharunderscore}{\kern0pt}tO}\ \isavar{gPi}\ \isavar{gSig}\ \isavar{gPlus}\ \isavar{gId}\ \isavar{gFin}\ \isavar{gNat}\ \isavar{gLam}\ \isavar{gApp}\ \isavar{gPair}\ \isavar{gSpl}\ \isavar{gInl}\ \isavar{gInr}\ \isavar{gCase}\ \isavar{gRefl}\ \isavar{gFinEl}\ \isavar{gFinRec}\ \isavar{gZero}\ \isavar{gSuc}\ \isavar{gRec}\ \isabound{a}{\isacharparenright}{\kern0pt}\ \isavar{gNat}\ \isavar{gBase}{\isacharparenright}{\kern0pt}\ {\isacharparenleft}{\kern0pt}\isaconst{gml{\isacharunderscore}{\kern0pt}jsig{\isachardot}{\kern0pt}gml{\isacharunderscore}{\kern0pt}Mor}\ \isavar{sS}\ \isavar{sMem}\ \isavar{W}\ \isavar{ent}\ {\isacharparenleft}{\kern0pt}{\isasymlambda}\isabound{{\isasymtau}}\ \isabound{u}\ \isabound{A}{\isachardot}{\kern0pt}\ \isabound{{\isasymtau}}\ {\isasymdownharpoonleft}\ \isaconst{gml{\isacharunderscore}{\kern0pt}fsig{\isachardot}{\kern0pt}gml{\isacharunderscore}{\kern0pt}tT}\ \isavar{gPi}\ \isavar{gSig}\ \isavar{gPlus}\ \isavar{gId}\ \isavar{gFin}\ \isavar{gNat}\ \isavar{gLam}\ \isavar{gApp}\ \isavar{gPair}\ \isavar{gSpl}\ \isavar{gInl}\ \isavar{gInr}\ \isavar{gCase}\ \isavar{gRefl}\ \isavar{gFinEl}\ \isavar{gFinRec}\ \isavar{gZero}\ \isavar{gSuc}\ \isavar{gRec}\ \isabound{A}{\isacharparenright}{\kern0pt}\ {\isacharparenleft}{\kern0pt}{\isasymlambda}\isabound{{\isasymtau}}\ \isabound{u}\ \isabound{a}{\isachardot}{\kern0pt}\ \isabound{{\isasymtau}}\ {\isasymdownharpoonleft}\ \isaconst{gml{\isacharunderscore}{\kern0pt}fsig{\isachardot}{\kern0pt}gml{\isacharunderscore}{\kern0pt}tO}\ \isavar{gPi}\ \isavar{gSig}\ \isavar{gPlus}\ \isavar{gId}\ \isavar{gFin}\ \isavar{gNat}\ \isavar{gLam}\ \isavar{gApp}\ \isavar{gPair}\ \isavar{gSpl}\ \isavar{gInl}\ \isavar{gInr}\ \isavar{gCase}\ \isavar{gRefl}\ \isavar{gFinEl}\ \isavar{gFinRec}\ \isavar{gZero}\ \isavar{gSuc}\ \isavar{gRec}\ \isabound{a}{\isacharparenright}{\kern0pt}\ \isavar{gNat}\ \isavar{gBase}{\isacharparenright}{\kern0pt}\ \isavar{J}}%
}%
\SNIP{Hybrids-Paper-Statements:thm:gml-interp-fin-ElEq-closed+1-0}{%
\isakeywordONE{thm}\isamarkupfalse%
\ gml{\isacharunderscore}{\kern0pt}interp{\isacharunderscore}{\kern0pt}fin{\isacharunderscore}{\kern0pt}ElEq{\isacharunderscore}{\kern0pt}closed%
\isanewline%
}%
\SNIP{Hybrids-Paper-Statements:thm:gml-interp-fin-ElEq-closed+1-1}{%
\isa{{\isasymlbrakk}\isaconst{gml{\isacharunderscore}{\kern0pt}ffall}\ \isavar{sS}\ \isavar{sEq}\ \isavar{sMem}\ \isavar{sAll}\ \isavar{W}\ \isavar{HS}\ \isavar{ent}\ \isavar{gPi}\ \isavar{gSig}\ \isavar{gPlus}\ \isavar{gId}\ \isavar{gFin}\ \isavar{gNat}\ \isavar{gLam}\ \isavar{gApp}\ \isavar{gPair}\ \isavar{gSpl}\ \isavar{gInl}\ \isavar{gInr}\ \isavar{gCase}\ \isavar{gRefl}\ \isavar{gFinEl}\ \isavar{gFinRec}\ \isavar{gZero}\ \isavar{gSuc}\ \isavar{gRec}{\isacharsemicolon}{\kern0pt}\ \isaconst{gml{\isacharunderscore}{\kern0pt}der{\isacharunderscore}{\kern0pt}fin}\ {\isacharparenleft}{\kern0pt}\isaconst{JElEq}\ {\isacharbrackleft}{\kern0pt}{\isacharbrackright}{\kern0pt}\ \isavar{a}\ \isavar{b}\ \isavar{A}{\isacharparenright}{\kern0pt}{\isacharsemicolon}{\kern0pt}\ \isaconst{wfcW}\ \isavar{W}\ \isavar{{\isasymDelta}}{\isacharsemicolon}{\kern0pt}\ {\isasymAnd}\isabound{{\isasymphi}}{\isachardot}{\kern0pt}\ \isavar{ent}\ \isavar{gBase}\ \isabound{{\isasymphi}}\ {\isasymLongrightarrow}\ \isavar{ent}\ \isavar{{\isasymDelta}}\ \isabound{{\isasymphi}}{\isasymrbrakk}\ {\isasymLongrightarrow}\ \isavar{ent}\ \isavar{{\isasymDelta}}\ {\isacharparenleft}{\kern0pt}\isavar{sEq}\ {\isacharparenleft}{\kern0pt}\isaconst{gml{\isacharunderscore}{\kern0pt}fsig{\isachardot}{\kern0pt}gml{\isacharunderscore}{\kern0pt}tO}\ \isavar{gPi}\ \isavar{gSig}\ \isavar{gPlus}\ \isavar{gId}\ \isavar{gFin}\ \isavar{gNat}\ \isavar{gLam}\ \isavar{gApp}\ \isavar{gPair}\ \isavar{gSpl}\ \isavar{gInl}\ \isavar{gInr}\ \isavar{gCase}\ \isavar{gRefl}\ \isavar{gFinEl}\ \isavar{gFinRec}\ \isavar{gZero}\ \isavar{gSuc}\ \isavar{gRec}\ \isavar{a}{\isacharparenright}{\kern0pt}\ {\isacharparenleft}{\kern0pt}\isaconst{gml{\isacharunderscore}{\kern0pt}fsig{\isachardot}{\kern0pt}gml{\isacharunderscore}{\kern0pt}tO}\ \isavar{gPi}\ \isavar{gSig}\ \isavar{gPlus}\ \isavar{gId}\ \isavar{gFin}\ \isavar{gNat}\ \isavar{gLam}\ \isavar{gApp}\ \isavar{gPair}\ \isavar{gSpl}\ \isavar{gInl}\ \isavar{gInr}\ \isavar{gCase}\ \isavar{gRefl}\ \isavar{gFinEl}\ \isavar{gFinRec}\ \isavar{gZero}\ \isavar{gSuc}\ \isavar{gRec}\ \isavar{b}{\isacharparenright}{\kern0pt}{\isacharparenright}{\kern0pt}}%
}%
\SNIP{Hybrids-Paper-Statements:thm:gml-interp-fin-El-closed+1-0}{%
\isakeywordONE{thm}\isamarkupfalse%
\ gml{\isacharunderscore}{\kern0pt}interp{\isacharunderscore}{\kern0pt}fin{\isacharunderscore}{\kern0pt}El{\isacharunderscore}{\kern0pt}closed%
\isanewline%
}%
\SNIP{Hybrids-Paper-Statements:thm:gml-interp-fin-El-closed+1-1}{%
\isa{{\isasymlbrakk}\isaconst{gml{\isacharunderscore}{\kern0pt}ffall}\ \isavar{sS}\ \isavar{sEq}\ \isavar{sMem}\ \isavar{sAll}\ \isavar{W}\ \isavar{HS}\ \isavar{ent}\ \isavar{gPi}\ \isavar{gSig}\ \isavar{gPlus}\ \isavar{gId}\ \isavar{gFin}\ \isavar{gNat}\ \isavar{gLam}\ \isavar{gApp}\ \isavar{gPair}\ \isavar{gSpl}\ \isavar{gInl}\ \isavar{gInr}\ \isavar{gCase}\ \isavar{gRefl}\ \isavar{gFinEl}\ \isavar{gFinRec}\ \isavar{gZero}\ \isavar{gSuc}\ \isavar{gRec}{\isacharsemicolon}{\kern0pt}\ \isaconst{gml{\isacharunderscore}{\kern0pt}der{\isacharunderscore}{\kern0pt}fin}\ {\isacharparenleft}{\kern0pt}\isaconst{JEl}\ {\isacharbrackleft}{\kern0pt}{\isacharbrackright}{\kern0pt}\ \isavar{a}\ \isavar{A}{\isacharparenright}{\kern0pt}{\isacharsemicolon}{\kern0pt}\ \isaconst{wfcW}\ \isavar{W}\ \isavar{{\isasymDelta}}{\isacharsemicolon}{\kern0pt}\ {\isasymAnd}\isabound{{\isasymphi}}{\isachardot}{\kern0pt}\ \isavar{ent}\ \isavar{gBase}\ \isabound{{\isasymphi}}\ {\isasymLongrightarrow}\ \isavar{ent}\ \isavar{{\isasymDelta}}\ \isabound{{\isasymphi}}{\isasymrbrakk}\ {\isasymLongrightarrow}\ \isavar{ent}\ \isavar{{\isasymDelta}}\ {\isacharparenleft}{\kern0pt}\isavar{sS}\ {\isacharparenleft}{\kern0pt}\isaconst{gml{\isacharunderscore}{\kern0pt}fsig{\isachardot}{\kern0pt}gml{\isacharunderscore}{\kern0pt}tT}\ \isavar{gPi}\ \isavar{gSig}\ \isavar{gPlus}\ \isavar{gId}\ \isavar{gFin}\ \isavar{gNat}\ \isavar{gLam}\ \isavar{gApp}\ \isavar{gPair}\ \isavar{gSpl}\ \isavar{gInl}\ \isavar{gInr}\ \isavar{gCase}\ \isavar{gRefl}\ \isavar{gFinEl}\ \isavar{gFinRec}\ \isavar{gZero}\ \isavar{gSuc}\ \isavar{gRec}\ \isavar{A}{\isacharparenright}{\kern0pt}{\isacharparenright}{\kern0pt}\isasep\isanewline%
}%
\SNIP{Hybrids-Paper-Statements:thm:gml-interp-fin-El-closed+1-2}{%
{\isasymlbrakk}\isaconst{gml{\isacharunderscore}{\kern0pt}ffall}\ \isavar{sS}\ \isavar{sEq}\ \isavar{sMem}\ \isavar{sAll}\ \isavar{W}\ \isavar{HS}\ \isavar{ent}\ \isavar{gPi}\ \isavar{gSig}\ \isavar{gPlus}\ \isavar{gId}\ \isavar{gFin}\ \isavar{gNat}\ \isavar{gLam}\ \isavar{gApp}\ \isavar{gPair}\ \isavar{gSpl}\ \isavar{gInl}\ \isavar{gInr}\ \isavar{gCase}\ \isavar{gRefl}\ \isavar{gFinEl}\ \isavar{gFinRec}\ \isavar{gZero}\ \isavar{gSuc}\ \isavar{gRec}{\isacharsemicolon}{\kern0pt}\ \isaconst{gml{\isacharunderscore}{\kern0pt}der{\isacharunderscore}{\kern0pt}fin}\ {\isacharparenleft}{\kern0pt}\isaconst{JEl}\ {\isacharbrackleft}{\kern0pt}{\isacharbrackright}{\kern0pt}\ \isavar{a}\ \isavar{A}{\isacharparenright}{\kern0pt}{\isacharsemicolon}{\kern0pt}\ \isaconst{wfcW}\ \isavar{W}\ \isavar{{\isasymDelta}}{\isacharsemicolon}{\kern0pt}\ {\isasymAnd}\isabound{{\isasymphi}}{\isachardot}{\kern0pt}\ \isavar{ent}\ \isavar{gBase}\ \isabound{{\isasymphi}}\ {\isasymLongrightarrow}\ \isavar{ent}\ \isavar{{\isasymDelta}}\ \isabound{{\isasymphi}}{\isasymrbrakk}\ {\isasymLongrightarrow}\ \isavar{ent}\ \isavar{{\isasymDelta}}\ {\isacharparenleft}{\kern0pt}\isavar{sMem}\ {\isacharparenleft}{\kern0pt}\isaconst{gml{\isacharunderscore}{\kern0pt}fsig{\isachardot}{\kern0pt}gml{\isacharunderscore}{\kern0pt}tO}\ \isavar{gPi}\ \isavar{gSig}\ \isavar{gPlus}\ \isavar{gId}\ \isavar{gFin}\ \isavar{gNat}\ \isavar{gLam}\ \isavar{gApp}\ \isavar{gPair}\ \isavar{gSpl}\ \isavar{gInl}\ \isavar{gInr}\ \isavar{gCase}\ \isavar{gRefl}\ \isavar{gFinEl}\ \isavar{gFinRec}\ \isavar{gZero}\ \isavar{gSuc}\ \isavar{gRec}\ \isavar{a}{\isacharparenright}{\kern0pt}\ {\isacharparenleft}{\kern0pt}\isaconst{gml{\isacharunderscore}{\kern0pt}fsig{\isachardot}{\kern0pt}gml{\isacharunderscore}{\kern0pt}tT}\ \isavar{gPi}\ \isavar{gSig}\ \isavar{gPlus}\ \isavar{gId}\ \isavar{gFin}\ \isavar{gNat}\ \isavar{gLam}\ \isavar{gApp}\ \isavar{gPair}\ \isavar{gSpl}\ \isavar{gInl}\ \isavar{gInr}\ \isavar{gCase}\ \isavar{gRefl}\ \isavar{gFinEl}\ \isavar{gFinRec}\ \isavar{gZero}\ \isavar{gSuc}\ \isavar{gRec}\ \isavar{A}{\isacharparenright}{\kern0pt}{\isacharparenright}{\kern0pt}}%
}%
\SNIP{Hybrids-Paper-Statements:thm:gml-ok-closed+1-0}{%
\isakeywordONE{thm}\isamarkupfalse%
\ gml{\isacharunderscore}{\kern0pt}ok{\isacharunderscore}{\kern0pt}closed%
\isanewline%
}%
\SNIP{Hybrids-Paper-Statements:thm:gml-ok-closed+1-1}{%
\isa{{\isasymlbrakk}\isaconst{gml{\isacharunderscore}{\kern0pt}ffall}\ \isavar{sS}\ \isavar{sEq}\ \isavar{sMem}\ \isavar{sAll}\ \isavar{W}\ \isavar{HS}\ \isavar{ent}\ \isavar{gPi}\ \isavar{gSig}\ \isavar{gPlus}\ \isavar{gId}\ \isavar{gFin}\ \isavar{gNat}\ \isavar{gLam}\ \isavar{gApp}\ \isavar{gPair}\ \isavar{gSpl}\ \isavar{gInl}\ \isavar{gInr}\ \isavar{gCase}\ \isavar{gRefl}\ \isavar{gFinEl}\ \isavar{gFinRec}\ \isavar{gZero}\ \isavar{gSuc}\ \isavar{gRec}{\isacharsemicolon}{\kern0pt}\ \isaconst{wfcW}\ \isavar{W}\ \isavar{{\isasymDelta}}{\isacharsemicolon}{\kern0pt}\ {\isasymAnd}\isabound{{\isasymphi}}{\isachardot}{\kern0pt}\ \isavar{ent}\ \isavar{gBase}\ \isabound{{\isasymphi}}\ {\isasymLongrightarrow}\ \isavar{ent}\ \isavar{{\isasymDelta}}\ \isabound{{\isasymphi}}{\isasymrbrakk}\ {\isasymLongrightarrow}\ \isaconst{gml{\isacharunderscore}{\kern0pt}jsig{\isachardot}{\kern0pt}gml{\isacharunderscore}{\kern0pt}ok}\ \isavar{sS}\ \isavar{sMem}\ \isavar{W}\ \isavar{ent}\ {\isacharparenleft}{\kern0pt}{\isasymlambda}\isabound{{\isasymtau}}\ \isabound{u}\ \isabound{A}{\isachardot}{\kern0pt}\ \isabound{{\isasymtau}}\ {\isasymdownharpoonleft}\ \isaconst{gml{\isacharunderscore}{\kern0pt}fsig{\isachardot}{\kern0pt}gml{\isacharunderscore}{\kern0pt}tT}\ \isavar{gPi}\ \isavar{gSig}\ \isavar{gPlus}\ \isavar{gId}\ \isavar{gFin}\ \isavar{gNat}\ \isavar{gLam}\ \isavar{gApp}\ \isavar{gPair}\ \isavar{gSpl}\ \isavar{gInl}\ \isavar{gInr}\ \isavar{gCase}\ \isavar{gRefl}\ \isavar{gFinEl}\ \isavar{gFinRec}\ \isavar{gZero}\ \isavar{gSuc}\ \isavar{gRec}\ \isabound{A}{\isacharparenright}{\kern0pt}\ \isavar{gNat}\ \isavar{gBase}\ \isavar{{\isasymDelta}}\ \isaconst{trmVar}\ {\isacharbrackleft}{\kern0pt}{\isacharbrackright}{\kern0pt}}%
}%
\SNIP{Hybrids-Paper-Statements:context:gsetW+1-0}{%
\isakeywordONE{context}\isamarkupfalse%
\ gsetW%
}%
\SNIP{Hybrids-Paper-Statements:thm:gml-leib-eq+1-0}{%
\isakeywordONE{thm}\isamarkupfalse%
\ gml{\isacharunderscore}{\kern0pt}leib{\isacharunderscore}{\kern0pt}eq%
\isanewline%
}%
\SNIP{Hybrids-Paper-Statements:thm:gml-leib-eq+1-1}{%
\isa{{\isasymlbrakk}\isaconst{gsetW}\ \isavar{sS}\ \isavar{sEq}\ \isavar{sMem}\ \isavar{sAll}\ \isavar{W}\ \isavar{HS}\ \isavar{ent}{\isacharsemicolon}{\kern0pt}\ \isavar{ent}\ \isavar{{\isasymDelta}}\ {\isacharparenleft}{\kern0pt}\isavar{sEq}\ \isavar{x}\ \isavar{x{\isacharprime}{\kern0pt}}{\isacharparenright}{\kern0pt}{\isacharsemicolon}{\kern0pt}\ \isavar{ent}\ \isavar{{\isasymDelta}}\ {\isacharparenleft}{\kern0pt}\isavar{sS}\ {\isacharparenleft}{\kern0pt}\isaconst{bsub}\ \isavar{x}\ \isavar{t}{\isacharparenright}{\kern0pt}{\isacharparenright}{\kern0pt}{\isacharsemicolon}{\kern0pt}\ \isavar{W}\ \isavar{t}{\isasymrbrakk}\ {\isasymLongrightarrow}\ \isavar{ent}\ \isavar{{\isasymDelta}}\ {\isacharparenleft}{\kern0pt}\isavar{sEq}\ {\isacharparenleft}{\kern0pt}\isaconst{bsub}\ \isavar{x}\ \isavar{t}{\isacharparenright}{\kern0pt}\ {\isacharparenleft}{\kern0pt}\isaconst{bsub}\ \isavar{x{\isacharprime}{\kern0pt}}\ \isavar{t}{\isacharparenright}{\kern0pt}{\isacharparenright}{\kern0pt}}%
}%
\SNIP{Hybrids-Paper-Statements:thm:gml-leib-mem+1-0}{%
\isakeywordONE{thm}\isamarkupfalse%
\ gml{\isacharunderscore}{\kern0pt}leib{\isacharunderscore}{\kern0pt}mem%
\isanewline%
}%
\SNIP{Hybrids-Paper-Statements:thm:gml-leib-mem+1-1}{%
\isa{{\isasymlbrakk}\isaconst{gsetW}\ \isavar{sS}\ \isavar{sEq}\ \isavar{sMem}\ \isavar{sAll}\ \isavar{W}\ \isavar{HS}\ \isavar{ent}{\isacharsemicolon}{\kern0pt}\ \isavar{ent}\ \isavar{{\isasymDelta}}\ {\isacharparenleft}{\kern0pt}\isavar{sEq}\ \isavar{x}\ \isavar{x{\isacharprime}{\kern0pt}}{\isacharparenright}{\kern0pt}{\isacharsemicolon}{\kern0pt}\ \isavar{ent}\ \isavar{{\isasymDelta}}\ {\isacharparenleft}{\kern0pt}\isavar{sMem}\ \isavar{y}\ {\isacharparenleft}{\kern0pt}\isaconst{bsub}\ \isavar{x}\ \isavar{t}{\isacharparenright}{\kern0pt}{\isacharparenright}{\kern0pt}{\isacharsemicolon}{\kern0pt}\ \isavar{W}\ \isavar{t}{\isasymrbrakk}\ {\isasymLongrightarrow}\ \isavar{ent}\ \isavar{{\isasymDelta}}\ {\isacharparenleft}{\kern0pt}\isavar{sMem}\ \isavar{y}\ {\isacharparenleft}{\kern0pt}\isaconst{bsub}\ \isavar{x{\isacharprime}{\kern0pt}}\ \isavar{t}{\isacharparenright}{\kern0pt}{\isacharparenright}{\kern0pt}}%
}%
\SNIP{Hybrids-Paper-Statements:thm:gx0-XD-triv+1-0}{%
\isakeywordONE{thm}\isamarkupfalse%
\ gx{\isadigit{0}}{\isacharunderscore}{\kern0pt}XD{\isacharunderscore}{\kern0pt}triv%
\isanewline%
}%
\SNIP{Hybrids-Paper-Statements:thm:gx0-XD-triv+1-1}{%
\isa{\isaconst{gsetW}\ \isavar{sS}\ \isavar{sEq}\ \isavar{sMem}\ \isavar{sAll}\ \isavar{W}\ \isavar{HS}\ \isavar{ent}\ {\isasymLongrightarrow}\ \isaconst{gx{\isacharunderscore}{\kern0pt}set{\isachardot}{\kern0pt}gx{\isacharunderscore}{\kern0pt}XD}\ \isavar{sS}\ \isavar{W}\ \isavar{ent}\ {\isacharbraceleft}{\kern0pt}{\isacharbraceright}{\kern0pt}\ {\isacharparenleft}{\kern0pt}{\isasymlambda}{\isacharunderscore}{\kern0pt}{\isachardot}{\kern0pt}\ {\isadigit{0}}{\isacharparenright}{\kern0pt}\ {\isacharparenleft}{\kern0pt}{\isasymlambda}{\isacharunderscore}{\kern0pt}\ {\isacharunderscore}{\kern0pt}{\isachardot}{\kern0pt}\ \isactrlbold {\isasymbottom}{\isacharparenright}{\kern0pt}\ \isavar{{\isasymGamma}\isactrlsub {\isadigit{0}}}}%
}%
\SNIP{Hybrids-Paper-Statements:thm:gz-J-gx0+1-0}{%
\isakeywordONE{thm}\isamarkupfalse%
\ gz{\isacharunderscore}{\kern0pt}J{\isacharunderscore}{\kern0pt}gx{\isadigit{0}}%
\isanewline%
}%
\SNIP{Hybrids-Paper-Statements:thm:gz-J-gx0+1-1}{%
\isa{\isaconst{gsetW}\ \isavar{sS}\ \isavar{sEq}\ \isavar{sMem}\ \isavar{sAll}\ \isavar{W}\ \isavar{HS}\ \isavar{ent}\ {\isasymLongrightarrow}\ \isaconst{gx{\isacharunderscore}{\kern0pt}set{\isachardot}{\kern0pt}gx{\isacharunderscore}{\kern0pt}J}\ \isavar{sS}\ \isavar{sEq}\ \isavar{sMem}\ \isavar{sAll}\ \isavar{ent}\ {\isacharbraceleft}{\kern0pt}{\isacharbraceright}{\kern0pt}\ {\isacharparenleft}{\kern0pt}{\isasymlambda}{\isacharunderscore}{\kern0pt}{\isachardot}{\kern0pt}\ {\isadigit{0}}{\isacharparenright}{\kern0pt}\ {\isacharparenleft}{\kern0pt}{\isasymlambda}{\isacharunderscore}{\kern0pt}\ {\isacharunderscore}{\kern0pt}{\isachardot}{\kern0pt}\ \isactrlbold {\isasymbottom}{\isacharparenright}{\kern0pt}\ {\isacharequal}{\kern0pt}\ \isaconst{gsetW{\isachardot}{\kern0pt}gz{\isacharunderscore}{\kern0pt}J}\ \isavar{sS}\ \isavar{sEq}\ \isavar{sMem}\ \isavar{sAll}\ \isavar{ent}}%
}%
\SNIP{Hybrids-Paper-Statements:thm:gs-allE-beta+2-0}{%
\isakeywordONE{thm}\isamarkupfalse%
\ gs{\isacharunderscore}{\kern0pt}allE{\isacharunderscore}{\kern0pt}beta%
\isanewline%
}%
\SNIP{Hybrids-Paper-Statements:thm:gs-allE-beta+2-1}{%
\isa{{\isasymlbrakk}\isaconst{gsetW}\ \isavar{sS}\ \isavar{sEq}\ \isavar{sMem}\ \isavar{sAll}\ \isavar{W}\ \isavar{HS}\ \isavar{ent}{\isacharsemicolon}{\kern0pt}\ \isavar{ent}\ \isavar{{\isasymGamma}}\ {\isacharparenleft}{\kern0pt}\isavar{sAll}\ {\isacharparenleft}{\kern0pt}\isactrlbold {\isasymlambda}\isavar{b}{\isacharparenright}{\kern0pt}{\isacharparenright}{\kern0pt}{\isacharsemicolon}{\kern0pt}\ \isavar{ent}\ \isavar{{\isasymGamma}}\ {\isacharparenleft}{\kern0pt}\isavar{sS}\ \isavar{x}{\isacharparenright}{\kern0pt}{\isasymrbrakk}\ {\isasymLongrightarrow}\ \isavar{ent}\ \isavar{{\isasymGamma}}\ {\isacharparenleft}{\kern0pt}\isaconst{bsub}\ \isavar{x}\ \isavar{b}{\isacharparenright}{\kern0pt}}%
}%
\SNIP{Hybrids-Paper-Statements:thm:gs-allI-fr+2-0}{%
\isakeywordONE{thm}\isamarkupfalse%
\ gs{\isacharunderscore}{\kern0pt}allI{\isacharunderscore}{\kern0pt}fr%
\isanewline%
}%
\SNIP{Hybrids-Paper-Statements:thm:gs-allI-fr+2-1}{%
\isa{{\isasymlbrakk}\isaconst{gsetW}\ \isavar{sS}\ \isavar{sEq}\ \isavar{sMem}\ \isavar{sAll}\ \isavar{W}\ \isavar{HS}\ \isavar{ent}{\isacharsemicolon}{\kern0pt}\ \isaconst{wfcW}\ \isavar{W}\ \isavar{{\isasymGamma}}{\isacharsemicolon}{\kern0pt}\ {\isasymnot}\ \isaconst{free}\ \isavar{i}\ \isavar{{\isasymGamma}}{\isacharsemicolon}{\kern0pt}\ {\isasymnot}\ \isaconst{free}\ \isavar{i}\ {\isacharparenleft}{\kern0pt}\isactrlbold {\isasymlambda}\isavar{b}{\isacharparenright}{\kern0pt}{\isacharsemicolon}{\kern0pt}\ \isavar{ent}\ {\isacharparenleft}{\kern0pt}\isavar{sS}\ {\isacharparenleft}{\kern0pt}\isaconst{trmVar}\ \isavar{i}{\isacharparenright}{\kern0pt}\ {\isasymtriangleright}\ \isavar{{\isasymGamma}}{\isacharparenright}{\kern0pt}\ {\isacharparenleft}{\kern0pt}\isaconst{bsub}\ {\isacharparenleft}{\kern0pt}\isaconst{trmVar}\ \isavar{i}{\isacharparenright}{\kern0pt}\ \isavar{b}{\isacharparenright}{\kern0pt}{\isasymrbrakk}\ {\isasymLongrightarrow}\ \isavar{ent}\ \isavar{{\isasymGamma}}\ {\isacharparenleft}{\kern0pt}\isavar{sAll}\ {\isacharparenleft}{\kern0pt}\isactrlbold {\isasymlambda}\isavar{b}{\isacharparenright}{\kern0pt}{\isacharparenright}{\kern0pt}}%
}%
\SNIP{Hybrids-Paper-Statements:thm:gs-allI-open+2-0}{%
\isakeywordONE{thm}\isamarkupfalse%
\ gs{\isacharunderscore}{\kern0pt}allI{\isacharunderscore}{\kern0pt}open%
\isanewline%
}%
\SNIP{Hybrids-Paper-Statements:thm:gs-allI-open+2-1}{%
\isa{{\isasymlbrakk}\isaconst{gsetW}\ \isavar{sS}\ \isavar{sEq}\ \isavar{sMem}\ \isavar{sAll}\ \isavar{W}\ \isavar{HS}\ \isavar{ent}{\isacharsemicolon}{\kern0pt}\ \isavar{ent}\ {\isacharparenleft}{\kern0pt}\isavar{sS}\ \isactrlbold v\isactrlsub {\isadigit{0}}\ {\isasymtriangleright}\ {\isasymupharpoonleft}\isavar{{\isasymGamma}}{\isacharparenright}{\kern0pt}\ \isavar{c}{\isasymrbrakk}\ {\isasymLongrightarrow}\ \isavar{ent}\ \isavar{{\isasymGamma}}\ {\isacharparenleft}{\kern0pt}\isavar{sAll}\ {\isacharparenleft}{\kern0pt}\isactrlbold {\isasymlambda}\isavar{c}{\isacharparenright}{\kern0pt}{\isacharparenright}{\kern0pt}}%
}%
\SNIP{Hybrids-Paper-Statements:thm:gs-andI+2-0}{%
\isakeywordONE{thm}\isamarkupfalse%
\ gs{\isacharunderscore}{\kern0pt}andI%
\isanewline%
}%
\SNIP{Hybrids-Paper-Statements:thm:gs-andI+2-1}{%
\isa{{\isasymlbrakk}\isaconst{gsetW}\ \isavar{sS}\ \isavar{sEq}\ \isavar{sMem}\ \isavar{sAll}\ \isavar{W}\ \isavar{HS}\ \isavar{ent}{\isacharsemicolon}{\kern0pt}\ \isavar{ent}\ \isavar{{\isasymGamma}}\ \isavar{a}{\isacharsemicolon}{\kern0pt}\ \isavar{ent}\ \isavar{{\isasymGamma}}\ \isavar{b}{\isasymrbrakk}\ {\isasymLongrightarrow}\ \isavar{ent}\ \isavar{{\isasymGamma}}\ {\isacharparenleft}{\kern0pt}\isavar{a}\ \isactrlbold {\isasymand}\ \isavar{b}{\isacharparenright}{\kern0pt}}%
}%
\SNIP{Hybrids-Paper-Statements:thm:gs-and-TB+2-0}{%
\isakeywordONE{thm}\isamarkupfalse%
\ gs{\isacharunderscore}{\kern0pt}and{\isacharunderscore}{\kern0pt}TB%
\isanewline%
}%
\SNIP{Hybrids-Paper-Statements:thm:gs-and-TB+2-1}{%
\isa{{\isasymlbrakk}\isaconst{gsetW}\ \isavar{sS}\ \isavar{sEq}\ \isavar{sMem}\ \isavar{sAll}\ \isavar{W}\ \isavar{HS}\ \isavar{ent}{\isacharsemicolon}{\kern0pt}\ \isavar{ent}\ \isavar{{\isasymGamma}}\ {\isacharparenleft}{\kern0pt}\isavar{p}\ \isactrlbold B{\isacharparenright}{\kern0pt}{\isacharsemicolon}{\kern0pt}\ \isavar{ent}\ {\isacharparenleft}{\kern0pt}\isavar{p}\ {\isasymtriangleright}\ \isavar{{\isasymGamma}}{\isacharparenright}{\kern0pt}\ {\isacharparenleft}{\kern0pt}\isavar{q}\ \isactrlbold B{\isacharparenright}{\kern0pt}{\isasymrbrakk}\ {\isasymLongrightarrow}\ \isavar{ent}\ \isavar{{\isasymGamma}}\ {\isacharparenleft}{\kern0pt}\isavar{p}\ \isactrlbold {\isasymand}\ \isavar{q}\ \isactrlbold B{\isacharparenright}{\kern0pt}}%
}%
\SNIP{Hybrids-Paper-Statements:thm:gs-ballI+2-0}{%
\isakeywordONE{thm}\isamarkupfalse%
\ gs{\isacharunderscore}{\kern0pt}ballI%
\isanewline%
}%
\SNIP{Hybrids-Paper-Statements:thm:gs-ballI+2-1}{%
\isa{{\isasymlbrakk}\isaconst{gsetW}\ \isavar{sS}\ \isavar{sEq}\ \isavar{sMem}\ \isavar{sAll}\ \isavar{W}\ \isavar{HS}\ \isavar{ent}{\isacharsemicolon}{\kern0pt}\ \isaconst{wfcW}\ \isavar{W}\ \isavar{{\isasymGamma}}{\isacharsemicolon}{\kern0pt}\ \isavar{ent}\ \isavar{{\isasymGamma}}\ {\isacharparenleft}{\kern0pt}\isavar{sS}\ \isavar{a}{\isacharparenright}{\kern0pt}{\isacharsemicolon}{\kern0pt}\ \isavar{W}\ \isavar{g}{\isacharsemicolon}{\kern0pt}\ {\isasymAnd}\isabound{{\isasymDelta}}\ \isabound{x}{\isachardot}{\kern0pt}\ {\isasymlbrakk}\isaconst{wfcW}\ \isavar{W}\ \isabound{{\isasymDelta}}{\isacharsemicolon}{\kern0pt}\ {\isasymAnd}\isabound{{\isasymphi}}{\isachardot}{\kern0pt}\ \isavar{ent}\ \isavar{{\isasymGamma}}\ \isabound{{\isasymphi}}\ {\isasymLongrightarrow}\ \isavar{ent}\ \isabound{{\isasymDelta}}\ \isabound{{\isasymphi}}{\isacharsemicolon}{\kern0pt}\ \isavar{ent}\ \isabound{{\isasymDelta}}\ {\isacharparenleft}{\kern0pt}\isavar{sS}\ \isabound{x}{\isacharparenright}{\kern0pt}{\isacharsemicolon}{\kern0pt}\ \isavar{ent}\ \isabound{{\isasymDelta}}\ {\isacharparenleft}{\kern0pt}\isavar{sMem}\ \isabound{x}\ \isavar{a}{\isacharparenright}{\kern0pt}{\isasymrbrakk}\ {\isasymLongrightarrow}\ \isavar{ent}\ \isabound{{\isasymDelta}}\ {\isacharparenleft}{\kern0pt}\isavar{g}\ \isactrlbold {\isasymcdot}\ \isabound{x}{\isacharparenright}{\kern0pt}{\isasymrbrakk}\ {\isasymLongrightarrow}\ \isavar{ent}\ \isavar{{\isasymGamma}}\ {\isacharparenleft}{\kern0pt}\isaconst{gset{\isacharunderscore}{\kern0pt}ops{\isachardot}{\kern0pt}sBall}\ \isavar{sMem}\ \isavar{sAll}\ \isavar{a}\ \isavar{g}{\isacharparenright}{\kern0pt}}%
}%
\SNIP{Hybrids-Paper-Statements:thm:gs-contrapos+2-0}{%
\isakeywordONE{thm}\isamarkupfalse%
\ gs{\isacharunderscore}{\kern0pt}contrapos%
\isanewline%
}%
\SNIP{Hybrids-Paper-Statements:thm:gs-contrapos+2-1}{%
\isa{{\isasymlbrakk}\isaconst{gsetW}\ \isavar{sS}\ \isavar{sEq}\ \isavar{sMem}\ \isavar{sAll}\ \isavar{W}\ \isavar{HS}\ \isavar{ent}{\isacharsemicolon}{\kern0pt}\ \isavar{ent}\ \isavar{{\isasymGamma}}\ {\isacharparenleft}{\kern0pt}\isavar{p}\ \isactrlbold B{\isacharparenright}{\kern0pt}{\isacharsemicolon}{\kern0pt}\ \isavar{ent}\ {\isacharparenleft}{\kern0pt}\isavar{p}\ {\isasymtriangleright}\ \isavar{{\isasymGamma}}{\isacharparenright}{\kern0pt}\ \isavar{q}{\isacharsemicolon}{\kern0pt}\ \isavar{ent}\ \isavar{{\isasymGamma}}\ {\isacharparenleft}{\kern0pt}\isactrlbold {\isasymnot}\isavar{q}{\isacharparenright}{\kern0pt}{\isasymrbrakk}\ {\isasymLongrightarrow}\ \isavar{ent}\ \isavar{{\isasymGamma}}\ {\isacharparenleft}{\kern0pt}\isactrlbold {\isasymnot}\isavar{p}{\isacharparenright}{\kern0pt}}%
}%
\SNIP{Hybrids-Paper-Statements:thm:gs-conv-TB+2-0}{%
\isakeywordONE{thm}\isamarkupfalse%
\ gs{\isacharunderscore}{\kern0pt}conv{\isacharunderscore}{\kern0pt}TB%
\isanewline%
}%
\SNIP{Hybrids-Paper-Statements:thm:gs-conv-TB+2-1}{%
\isa{{\isasymlbrakk}\isaconst{gsetW}\ \isavar{sS}\ \isavar{sEq}\ \isavar{sMem}\ \isavar{sAll}\ \isavar{W}\ \isavar{HS}\ \isavar{ent}{\isacharsemicolon}{\kern0pt}\ \isavar{ent}\ \isavar{{\isasymGamma}}\ {\isacharparenleft}{\kern0pt}\isavar{q}\ \isactrlbold B{\isacharparenright}{\kern0pt}{\isacharsemicolon}{\kern0pt}\ \isavar{HS}\ \isavar{p}\ \isavar{q}{\isacharsemicolon}{\kern0pt}\ \isavar{W}\ \isavar{p}{\isasymrbrakk}\ {\isasymLongrightarrow}\ \isavar{ent}\ \isavar{{\isasymGamma}}\ {\isacharparenleft}{\kern0pt}\isavar{p}\ \isactrlbold B{\isacharparenright}{\kern0pt}}%
}%
\SNIP{Hybrids-Paper-Statements:thm:gs-eqD1+2-0}{%
\isakeywordONE{thm}\isamarkupfalse%
\ gs{\isacharunderscore}{\kern0pt}eqD{\isadigit{1}}%
\isanewline%
}%
\SNIP{Hybrids-Paper-Statements:thm:gs-eqD1+2-1}{%
\isa{{\isasymlbrakk}\isaconst{gsetW}\ \isavar{sS}\ \isavar{sEq}\ \isavar{sMem}\ \isavar{sAll}\ \isavar{W}\ \isavar{HS}\ \isavar{ent}{\isacharsemicolon}{\kern0pt}\ \isavar{ent}\ \isavar{{\isasymGamma}}\ {\isacharparenleft}{\kern0pt}\isavar{sEq}\ \isavar{a}\ \isavar{b}{\isacharparenright}{\kern0pt}{\isasymrbrakk}\ {\isasymLongrightarrow}\ \isavar{ent}\ \isavar{{\isasymGamma}}\ {\isacharparenleft}{\kern0pt}\isavar{sS}\ \isavar{a}{\isacharparenright}{\kern0pt}}%
}%
\SNIP{Hybrids-Paper-Statements:thm:gs-eqTI+2-0}{%
\isakeywordONE{thm}\isamarkupfalse%
\ gs{\isacharunderscore}{\kern0pt}eqTI%
\isanewline%
}%
\SNIP{Hybrids-Paper-Statements:thm:gs-eqTI+2-1}{%
\isa{{\isasymlbrakk}\isaconst{gsetW}\ \isavar{sS}\ \isavar{sEq}\ \isavar{sMem}\ \isavar{sAll}\ \isavar{W}\ \isavar{HS}\ \isavar{ent}{\isacharsemicolon}{\kern0pt}\ \isavar{ent}\ \isavar{{\isasymGamma}}\ {\isacharparenleft}{\kern0pt}\isavar{sS}\ \isavar{a}{\isacharparenright}{\kern0pt}{\isacharsemicolon}{\kern0pt}\ \isavar{ent}\ \isavar{{\isasymGamma}}\ {\isacharparenleft}{\kern0pt}\isavar{sS}\ \isavar{b}{\isacharparenright}{\kern0pt}{\isasymrbrakk}\ {\isasymLongrightarrow}\ \isavar{ent}\ \isavar{{\isasymGamma}}\ {\isacharparenleft}{\kern0pt}\isavar{sEq}\ \isavar{a}\ \isavar{b}\ \isactrlbold B{\isacharparenright}{\kern0pt}}%
}%
\SNIP{Hybrids-Paper-Statements:thm:gs-eq-refl+2-0}{%
\isakeywordONE{thm}\isamarkupfalse%
\ gs{\isacharunderscore}{\kern0pt}eq{\isacharunderscore}{\kern0pt}refl%
\isanewline%
}%
\SNIP{Hybrids-Paper-Statements:thm:gs-eq-refl+2-1}{%
\isa{{\isasymlbrakk}\isaconst{gsetW}\ \isavar{sS}\ \isavar{sEq}\ \isavar{sMem}\ \isavar{sAll}\ \isavar{W}\ \isavar{HS}\ \isavar{ent}{\isacharsemicolon}{\kern0pt}\ \isavar{ent}\ \isavar{{\isasymGamma}}\ {\isacharparenleft}{\kern0pt}\isavar{sS}\ \isavar{a}{\isacharparenright}{\kern0pt}{\isasymrbrakk}\ {\isasymLongrightarrow}\ \isavar{ent}\ \isavar{{\isasymGamma}}\ {\isacharparenleft}{\kern0pt}\isavar{sEq}\ \isavar{a}\ \isavar{a}{\isacharparenright}{\kern0pt}}%
}%
\SNIP{Hybrids-Paper-Statements:thm:gs-eq-subs+2-0}{%
\isakeywordONE{thm}\isamarkupfalse%
\ gs{\isacharunderscore}{\kern0pt}eq{\isacharunderscore}{\kern0pt}subs%
\isanewline%
}%
\SNIP{Hybrids-Paper-Statements:thm:gs-eq-subs+2-1}{%
\isa{{\isasymlbrakk}\isaconst{gsetW}\ \isavar{sS}\ \isavar{sEq}\ \isavar{sMem}\ \isavar{sAll}\ \isavar{W}\ \isavar{HS}\ \isavar{ent}{\isacharsemicolon}{\kern0pt}\ \isavar{ent}\ \isavar{{\isasymGamma}}\ {\isacharparenleft}{\kern0pt}\isavar{sEq}\ \isavar{a}\ \isavar{b}{\isacharparenright}{\kern0pt}{\isacharsemicolon}{\kern0pt}\ \isavar{ent}\ \isavar{{\isasymGamma}}\ {\isacharparenleft}{\kern0pt}{\isacharbrackleft}{\kern0pt}\isavar{i}{\isasymZpinj}\isavar{a}{\isacharbrackright}{\kern0pt}\isavar{p}{\isacharparenright}{\kern0pt}{\isacharsemicolon}{\kern0pt}\ \isavar{W}\ \isavar{p}{\isasymrbrakk}\ {\isasymLongrightarrow}\ \isavar{ent}\ \isavar{{\isasymGamma}}\ {\isacharparenleft}{\kern0pt}{\isacharbrackleft}{\kern0pt}\isavar{i}{\isasymZpinj}\isavar{b}{\isacharbrackright}{\kern0pt}\isavar{p}{\isacharparenright}{\kern0pt}}%
}%
\SNIP{Hybrids-Paper-Statements:thm:gs-eq-sym+2-0}{%
\isakeywordONE{thm}\isamarkupfalse%
\ gs{\isacharunderscore}{\kern0pt}eq{\isacharunderscore}{\kern0pt}sym%
\isanewline%
}%
\SNIP{Hybrids-Paper-Statements:thm:gs-eq-sym+2-1}{%
\isa{{\isasymlbrakk}\isaconst{gsetW}\ \isavar{sS}\ \isavar{sEq}\ \isavar{sMem}\ \isavar{sAll}\ \isavar{W}\ \isavar{HS}\ \isavar{ent}{\isacharsemicolon}{\kern0pt}\ \isavar{ent}\ \isavar{{\isasymGamma}}\ {\isacharparenleft}{\kern0pt}\isavar{sEq}\ \isavar{a}\ \isavar{b}{\isacharparenright}{\kern0pt}{\isasymrbrakk}\ {\isasymLongrightarrow}\ \isavar{ent}\ \isavar{{\isasymGamma}}\ {\isacharparenleft}{\kern0pt}\isavar{sEq}\ \isavar{b}\ \isavar{a}{\isacharparenright}{\kern0pt}}%
}%
\SNIP{Hybrids-Paper-Statements:thm:gs-eq-trans+2-0}{%
\isakeywordONE{thm}\isamarkupfalse%
\ gs{\isacharunderscore}{\kern0pt}eq{\isacharunderscore}{\kern0pt}trans%
\isanewline%
}%
\SNIP{Hybrids-Paper-Statements:thm:gs-eq-trans+2-1}{%
\isa{{\isasymlbrakk}\isaconst{gsetW}\ \isavar{sS}\ \isavar{sEq}\ \isavar{sMem}\ \isavar{sAll}\ \isavar{W}\ \isavar{HS}\ \isavar{ent}{\isacharsemicolon}{\kern0pt}\ \isavar{ent}\ \isavar{{\isasymGamma}}\ {\isacharparenleft}{\kern0pt}\isavar{sEq}\ \isavar{a}\ \isavar{b}{\isacharparenright}{\kern0pt}{\isacharsemicolon}{\kern0pt}\ \isavar{ent}\ \isavar{{\isasymGamma}}\ {\isacharparenleft}{\kern0pt}\isavar{sEq}\ \isavar{b}\ \isavar{c}{\isacharparenright}{\kern0pt}{\isasymrbrakk}\ {\isasymLongrightarrow}\ \isavar{ent}\ \isavar{{\isasymGamma}}\ {\isacharparenleft}{\kern0pt}\isavar{sEq}\ \isavar{a}\ \isavar{c}{\isacharparenright}{\kern0pt}}%
}%
\SNIP{Hybrids-Paper-Statements:thm:gs-iffI+2-0}{%
\isakeywordONE{thm}\isamarkupfalse%
\ gs{\isacharunderscore}{\kern0pt}iffI%
\isanewline%
}%
\SNIP{Hybrids-Paper-Statements:thm:gs-iffI+2-1}{%
\isa{{\isasymlbrakk}\isaconst{gsetW}\ \isavar{sS}\ \isavar{sEq}\ \isavar{sMem}\ \isavar{sAll}\ \isavar{W}\ \isavar{HS}\ \isavar{ent}{\isacharsemicolon}{\kern0pt}\ \isavar{ent}\ \isavar{{\isasymGamma}}\ {\isacharparenleft}{\kern0pt}\isavar{p}\ \isactrlbold B{\isacharparenright}{\kern0pt}{\isacharsemicolon}{\kern0pt}\ \isavar{ent}\ \isavar{{\isasymGamma}}\ {\isacharparenleft}{\kern0pt}\isavar{q}\ \isactrlbold B{\isacharparenright}{\kern0pt}{\isacharsemicolon}{\kern0pt}\ \isavar{ent}\ {\isacharparenleft}{\kern0pt}\isavar{p}\ {\isasymtriangleright}\ \isavar{{\isasymGamma}}{\isacharparenright}{\kern0pt}\ \isavar{q}{\isacharsemicolon}{\kern0pt}\ \isavar{ent}\ {\isacharparenleft}{\kern0pt}\isavar{q}\ {\isasymtriangleright}\ \isavar{{\isasymGamma}}{\isacharparenright}{\kern0pt}\ \isavar{p}{\isasymrbrakk}\ {\isasymLongrightarrow}\ \isavar{ent}\ \isavar{{\isasymGamma}}\ {\isacharparenleft}{\kern0pt}\isavar{p}\ \isactrlbold {\isasymlongleftrightarrow}\ \isavar{q}{\isacharparenright}{\kern0pt}}%
}%
\SNIP{Hybrids-Paper-Statements:thm:gs-memS+2-0}{%
\isakeywordONE{thm}\isamarkupfalse%
\ gs{\isacharunderscore}{\kern0pt}memS%
\isanewline%
}%
\SNIP{Hybrids-Paper-Statements:thm:gs-memS+2-1}{%
\isa{{\isasymlbrakk}\isaconst{gsetW}\ \isavar{sS}\ \isavar{sEq}\ \isavar{sMem}\ \isavar{sAll}\ \isavar{W}\ \isavar{HS}\ \isavar{ent}{\isacharsemicolon}{\kern0pt}\ \isavar{ent}\ \isavar{{\isasymGamma}}\ {\isacharparenleft}{\kern0pt}\isavar{sMem}\ \isavar{x}\ \isavar{a}{\isacharparenright}{\kern0pt}{\isacharsemicolon}{\kern0pt}\ \isavar{ent}\ \isavar{{\isasymGamma}}\ {\isacharparenleft}{\kern0pt}\isavar{sS}\ \isavar{a}{\isacharparenright}{\kern0pt}{\isasymrbrakk}\ {\isasymLongrightarrow}\ \isavar{ent}\ \isavar{{\isasymGamma}}\ {\isacharparenleft}{\kern0pt}\isavar{sS}\ \isavar{x}{\isacharparenright}{\kern0pt}}%
}%
\SNIP{Hybrids-Paper-Statements:thm:gs-memTI+2-0}{%
\isakeywordONE{thm}\isamarkupfalse%
\ gs{\isacharunderscore}{\kern0pt}memTI%
\isanewline%
}%
\SNIP{Hybrids-Paper-Statements:thm:gs-memTI+2-1}{%
\isa{{\isasymlbrakk}\isaconst{gsetW}\ \isavar{sS}\ \isavar{sEq}\ \isavar{sMem}\ \isavar{sAll}\ \isavar{W}\ \isavar{HS}\ \isavar{ent}{\isacharsemicolon}{\kern0pt}\ \isavar{ent}\ \isavar{{\isasymGamma}}\ {\isacharparenleft}{\kern0pt}\isavar{sS}\ \isavar{x}{\isacharparenright}{\kern0pt}{\isacharsemicolon}{\kern0pt}\ \isavar{ent}\ \isavar{{\isasymGamma}}\ {\isacharparenleft}{\kern0pt}\isavar{sS}\ \isavar{a}{\isacharparenright}{\kern0pt}{\isasymrbrakk}\ {\isasymLongrightarrow}\ \isavar{ent}\ \isavar{{\isasymGamma}}\ {\isacharparenleft}{\kern0pt}\isavar{sMem}\ \isavar{x}\ \isavar{a}\ \isactrlbold B{\isacharparenright}{\kern0pt}}%
}%
\SNIP{Hybrids-Paper-Statements:thm:gs-mem-eqL+2-0}{%
\isakeywordONE{thm}\isamarkupfalse%
\ gs{\isacharunderscore}{\kern0pt}mem{\isacharunderscore}{\kern0pt}eqL%
\isanewline%
}%
\SNIP{Hybrids-Paper-Statements:thm:gs-mem-eqL+2-1}{%
\isa{{\isasymlbrakk}\isaconst{gsetW}\ \isavar{sS}\ \isavar{sEq}\ \isavar{sMem}\ \isavar{sAll}\ \isavar{W}\ \isavar{HS}\ \isavar{ent}{\isacharsemicolon}{\kern0pt}\ \isavar{ent}\ \isavar{{\isasymGamma}}\ {\isacharparenleft}{\kern0pt}\isavar{sEq}\ \isavar{x}\ \isavar{y}{\isacharparenright}{\kern0pt}{\isacharsemicolon}{\kern0pt}\ \isavar{ent}\ \isavar{{\isasymGamma}}\ {\isacharparenleft}{\kern0pt}\isavar{sMem}\ \isavar{x}\ \isavar{a}{\isacharparenright}{\kern0pt}{\isasymrbrakk}\ {\isasymLongrightarrow}\ \isavar{ent}\ \isavar{{\isasymGamma}}\ {\isacharparenleft}{\kern0pt}\isavar{sMem}\ \isavar{y}\ \isavar{a}{\isacharparenright}{\kern0pt}}%
}%
\SNIP{Hybrids-Paper-Statements:thm:gs-mem-eqR+2-0}{%
\isakeywordONE{thm}\isamarkupfalse%
\ gs{\isacharunderscore}{\kern0pt}mem{\isacharunderscore}{\kern0pt}eqR%
\isanewline%
}%
\SNIP{Hybrids-Paper-Statements:thm:gs-mem-eqR+2-1}{%
\isa{{\isasymlbrakk}\isaconst{gsetW}\ \isavar{sS}\ \isavar{sEq}\ \isavar{sMem}\ \isavar{sAll}\ \isavar{W}\ \isavar{HS}\ \isavar{ent}{\isacharsemicolon}{\kern0pt}\ \isavar{ent}\ \isavar{{\isasymGamma}}\ {\isacharparenleft}{\kern0pt}\isavar{sEq}\ \isavar{a}\ \isavar{b}{\isacharparenright}{\kern0pt}{\isacharsemicolon}{\kern0pt}\ \isavar{ent}\ \isavar{{\isasymGamma}}\ {\isacharparenleft}{\kern0pt}\isavar{sMem}\ \isavar{x}\ \isavar{a}{\isacharparenright}{\kern0pt}{\isasymrbrakk}\ {\isasymLongrightarrow}\ \isavar{ent}\ \isavar{{\isasymGamma}}\ {\isacharparenleft}{\kern0pt}\isavar{sMem}\ \isavar{x}\ \isavar{b}{\isacharparenright}{\kern0pt}}%
}%
\SNIP{Hybrids-Paper-Statements:thm:gs-mem-hyp+2-0}{%
\isakeywordONE{thm}\isamarkupfalse%
\ gs{\isacharunderscore}{\kern0pt}mem{\isacharunderscore}{\kern0pt}hyp%
\isanewline%
}%
\SNIP{Hybrids-Paper-Statements:thm:gs-mem-hyp+2-1}{%
\isa{{\isasymlbrakk}\isaconst{gsetW}\ \isavar{sS}\ \isavar{sEq}\ \isavar{sMem}\ \isavar{sAll}\ \isavar{W}\ \isavar{HS}\ \isavar{ent}{\isacharsemicolon}{\kern0pt}\ \isavar{c}\ {\isacharbar}{\kern0pt}{\isasymin}{\isacharbar}{\kern0pt}\ \isavar{{\isasymGamma}}{\isacharsemicolon}{\kern0pt}\ \isavar{W}\ \isavar{c}{\isasymrbrakk}\ {\isasymLongrightarrow}\ \isavar{ent}\ \isavar{{\isasymGamma}}\ \isavar{c}}%
}%
\SNIP{Hybrids-Paper-Statements:thm:gs-not-allE+2-0}{%
\isakeywordONE{thm}\isamarkupfalse%
\ gs{\isacharunderscore}{\kern0pt}not{\isacharunderscore}{\kern0pt}allE%
\isanewline%
}%
\SNIP{Hybrids-Paper-Statements:thm:gs-not-allE+2-1}{%
\isa{{\isasymlbrakk}\isaconst{gsetW}\ \isavar{sS}\ \isavar{sEq}\ \isavar{sMem}\ \isavar{sAll}\ \isavar{W}\ \isavar{HS}\ \isavar{ent}{\isacharsemicolon}{\kern0pt}\ \isavar{ent}\ \isavar{{\isasymGamma}}\ {\isacharparenleft}{\kern0pt}\isactrlbold {\isasymnot}\isavar{sAll}\ \isavar{f}{\isacharparenright}{\kern0pt}{\isacharsemicolon}{\kern0pt}\ \isavar{ent}\ {\isacharparenleft}{\kern0pt}\isavar{sS}\ \isactrlbold v\isactrlsub {\isadigit{0}}\ {\isasymtriangleright}\ \isactrlbold {\isasymnot}{\isacharparenleft}{\kern0pt}{\isasymupharpoonleft}\isavar{f}{\isacharparenright}{\kern0pt}\ \isactrlbold {\isasymcdot}\ \isactrlbold v\isactrlsub {\isadigit{0}}\ {\isasymtriangleright}\ {\isasymupharpoonleft}\isavar{{\isasymGamma}}{\isacharparenright}{\kern0pt}\ {\isacharparenleft}{\kern0pt}{\isasymupharpoonleft}\isavar{c}{\isacharparenright}{\kern0pt}{\isasymrbrakk}\ {\isasymLongrightarrow}\ \isavar{ent}\ \isavar{{\isasymGamma}}\ \isavar{c}}%
}%
\SNIP{Hybrids-Paper-Statements:thm:gs-subD+2-0}{%
\isakeywordONE{thm}\isamarkupfalse%
\ gs{\isacharunderscore}{\kern0pt}subD%
\isanewline%
}%
\SNIP{Hybrids-Paper-Statements:thm:gs-subD+2-1}{%
\isa{{\isasymlbrakk}\isaconst{gsetW}\ \isavar{sS}\ \isavar{sEq}\ \isavar{sMem}\ \isavar{sAll}\ \isavar{W}\ \isavar{HS}\ \isavar{ent}{\isacharsemicolon}{\kern0pt}\ \isavar{ent}\ \isavar{{\isasymGamma}}\ {\isacharparenleft}{\kern0pt}\isaconst{gset{\isacharunderscore}{\kern0pt}ops{\isachardot}{\kern0pt}sSub}\ \isavar{sMem}\ \isavar{sAll}\ \isavar{a}\ \isavar{b}{\isacharparenright}{\kern0pt}{\isacharsemicolon}{\kern0pt}\ \isavar{ent}\ \isavar{{\isasymGamma}}\ {\isacharparenleft}{\kern0pt}\isavar{sS}\ \isavar{x}{\isacharparenright}{\kern0pt}{\isacharsemicolon}{\kern0pt}\ \isavar{ent}\ \isavar{{\isasymGamma}}\ {\isacharparenleft}{\kern0pt}\isavar{sMem}\ \isavar{x}\ \isavar{a}{\isacharparenright}{\kern0pt}{\isasymrbrakk}\ {\isasymLongrightarrow}\ \isavar{ent}\ \isavar{{\isasymGamma}}\ {\isacharparenleft}{\kern0pt}\isavar{sMem}\ \isavar{x}\ \isavar{b}{\isacharparenright}{\kern0pt}}%
}%
\SNIP{Hybrids-Paper-Statements:thm:gs-subI+2-0}{%
\isakeywordONE{thm}\isamarkupfalse%
\ gs{\isacharunderscore}{\kern0pt}subI%
\isanewline%
}%
\SNIP{Hybrids-Paper-Statements:thm:gs-subI+2-1}{%
\isa{{\isasymlbrakk}\isaconst{gsetW}\ \isavar{sS}\ \isavar{sEq}\ \isavar{sMem}\ \isavar{sAll}\ \isavar{W}\ \isavar{HS}\ \isavar{ent}{\isacharsemicolon}{\kern0pt}\ \isaconst{wfcW}\ \isavar{W}\ \isavar{{\isasymGamma}}{\isacharsemicolon}{\kern0pt}\ \isavar{ent}\ \isavar{{\isasymGamma}}\ {\isacharparenleft}{\kern0pt}\isavar{sS}\ \isavar{a}{\isacharparenright}{\kern0pt}{\isacharsemicolon}{\kern0pt}\ \isavar{W}\ \isavar{b}{\isacharsemicolon}{\kern0pt}\ {\isasymAnd}\isabound{{\isasymDelta}}\ \isabound{x}{\isachardot}{\kern0pt}\ {\isasymlbrakk}\isaconst{wfcW}\ \isavar{W}\ \isabound{{\isasymDelta}}{\isacharsemicolon}{\kern0pt}\ {\isasymAnd}\isabound{{\isasymphi}}{\isachardot}{\kern0pt}\ \isavar{ent}\ \isavar{{\isasymGamma}}\ \isabound{{\isasymphi}}\ {\isasymLongrightarrow}\ \isavar{ent}\ \isabound{{\isasymDelta}}\ \isabound{{\isasymphi}}{\isacharsemicolon}{\kern0pt}\ \isavar{ent}\ \isabound{{\isasymDelta}}\ {\isacharparenleft}{\kern0pt}\isavar{sS}\ \isabound{x}{\isacharparenright}{\kern0pt}{\isacharsemicolon}{\kern0pt}\ \isavar{ent}\ \isabound{{\isasymDelta}}\ {\isacharparenleft}{\kern0pt}\isavar{sMem}\ \isabound{x}\ \isavar{a}{\isacharparenright}{\kern0pt}{\isasymrbrakk}\ {\isasymLongrightarrow}\ \isavar{ent}\ \isabound{{\isasymDelta}}\ {\isacharparenleft}{\kern0pt}\isavar{sMem}\ \isabound{x}\ \isavar{b}{\isacharparenright}{\kern0pt}{\isasymrbrakk}\ {\isasymLongrightarrow}\ \isavar{ent}\ \isavar{{\isasymGamma}}\ {\isacharparenleft}{\kern0pt}\isaconst{gset{\isacharunderscore}{\kern0pt}ops{\isachardot}{\kern0pt}sSub}\ \isavar{sMem}\ \isavar{sAll}\ \isavar{a}\ \isavar{b}{\isacharparenright}{\kern0pt}}%
}%
\SNIP{Hybrids-Paper-Statements:thm:gs-wpI-all+2-0}{%
\isakeywordONE{thm}\isamarkupfalse%
\ gs{\isacharunderscore}{\kern0pt}wpI{\isacharunderscore}{\kern0pt}all%
\isanewline%
}%
\SNIP{Hybrids-Paper-Statements:thm:gs-wpI-all+2-1}{%
\isa{{\isasymlbrakk}\isaconst{gsetW}\ \isavar{sS}\ \isavar{sEq}\ \isavar{sMem}\ \isavar{sAll}\ \isavar{W}\ \isavar{HS}\ \isavar{ent}{\isacharsemicolon}{\kern0pt}\ \isaconst{wfcW}\ \isavar{W}\ \isavar{{\isasymGamma}}{\isacharsemicolon}{\kern0pt}\ {\isasymAnd}\isabound{{\isasymDelta}}\ \isabound{x}{\isachardot}{\kern0pt}\ {\isasymlbrakk}\isaconst{wfcW}\ \isavar{W}\ \isabound{{\isasymDelta}}{\isacharsemicolon}{\kern0pt}\ {\isasymAnd}\isabound{{\isasymphi}}{\isachardot}{\kern0pt}\ \isavar{ent}\ \isavar{{\isasymGamma}}\ \isabound{{\isasymphi}}\ {\isasymLongrightarrow}\ \isavar{ent}\ \isabound{{\isasymDelta}}\ \isabound{{\isasymphi}}{\isacharsemicolon}{\kern0pt}\ \isavar{ent}\ \isabound{{\isasymDelta}}\ {\isacharparenleft}{\kern0pt}\isavar{sS}\ \isabound{x}{\isacharparenright}{\kern0pt}{\isasymrbrakk}\ {\isasymLongrightarrow}\ \isavar{ent}\ \isabound{{\isasymDelta}}\ {\isacharparenleft}{\kern0pt}\isaconst{bsub}\ \isabound{x}\ \isavar{b}{\isacharparenright}{\kern0pt}{\isasymrbrakk}\ {\isasymLongrightarrow}\ \isavar{ent}\ \isavar{{\isasymGamma}}\ {\isacharparenleft}{\kern0pt}\isavar{sAll}\ {\isacharparenleft}{\kern0pt}\isactrlbold {\isasymlambda}\isavar{b}{\isacharparenright}{\kern0pt}{\isacharparenright}{\kern0pt}}%
}%
\SNIP{Hybrids-Paper-Statements:thm:gz-allE-ms+2-0}{%
\isakeywordONE{thm}\isamarkupfalse%
\ gz{\isacharunderscore}{\kern0pt}allE{\isacharunderscore}{\kern0pt}ms%
\isanewline%
}%
\SNIP{Hybrids-Paper-Statements:thm:gz-allE-ms+2-1}{%
\isa{{\isasymlbrakk}\isaconst{gsetW}\ \isavar{sS}\ \isavar{sEq}\ \isavar{sMem}\ \isavar{sAll}\ \isavar{W}\ \isavar{HS}\ \isavar{ent}{\isacharsemicolon}{\kern0pt}\ \isavar{ent}\ \isavar{{\isasymDelta}}\ {\isacharparenleft}{\kern0pt}\isaconst{gzms}\ \isavar{ts}\ {\isasymdownharpoonleft}\ \isavar{sAll}\ {\isacharparenleft}{\kern0pt}\isactrlbold {\isasymlambda}\isavar{b}{\isacharparenright}{\kern0pt}{\isacharparenright}{\kern0pt}{\isacharsemicolon}{\kern0pt}\ \isavar{ent}\ \isavar{{\isasymDelta}}\ {\isacharparenleft}{\kern0pt}\isavar{sS}\ \isavar{x}{\isacharparenright}{\kern0pt}{\isasymrbrakk}\ {\isasymLongrightarrow}\ \isavar{ent}\ \isavar{{\isasymDelta}}\ {\isacharparenleft}{\kern0pt}\isaconst{gzms}\ {\isacharparenleft}{\kern0pt}\isavar{x}\ {\isacharhash}{\kern0pt}\ \isavar{ts}{\isacharparenright}{\kern0pt}\ {\isasymdownharpoonleft}\ \isavar{b}{\isacharparenright}{\kern0pt}}%
}%
\SNIP{Hybrids-Paper-Statements:thm:gz-allI-ms+2-0}{%
\isakeywordONE{thm}\isamarkupfalse%
\ gz{\isacharunderscore}{\kern0pt}allI{\isacharunderscore}{\kern0pt}ms%
\isanewline%
}%
\SNIP{Hybrids-Paper-Statements:thm:gz-allI-ms+2-1}{%
\isa{{\isasymlbrakk}\isaconst{gsetW}\ \isavar{sS}\ \isavar{sEq}\ \isavar{sMem}\ \isavar{sAll}\ \isavar{W}\ \isavar{HS}\ \isavar{ent}{\isacharsemicolon}{\kern0pt}\ \isaconst{wfcW}\ \isavar{W}\ \isavar{{\isasymDelta}}{\isacharsemicolon}{\kern0pt}\ {\isasymAnd}\isabound{{\isasymDelta}{\isacharprime}{\kern0pt}}\ \isabound{x}{\isachardot}{\kern0pt}\ {\isasymlbrakk}\isaconst{wfcW}\ \isavar{W}\ \isabound{{\isasymDelta}{\isacharprime}{\kern0pt}}{\isacharsemicolon}{\kern0pt}\ {\isasymAnd}\isabound{{\isasymphi}}{\isachardot}{\kern0pt}\ \isavar{ent}\ \isavar{{\isasymDelta}}\ \isabound{{\isasymphi}}\ {\isasymLongrightarrow}\ \isavar{ent}\ \isabound{{\isasymDelta}{\isacharprime}{\kern0pt}}\ \isabound{{\isasymphi}}{\isacharsemicolon}{\kern0pt}\ \isavar{ent}\ \isabound{{\isasymDelta}{\isacharprime}{\kern0pt}}\ {\isacharparenleft}{\kern0pt}\isavar{sS}\ \isabound{x}{\isacharparenright}{\kern0pt}{\isasymrbrakk}\ {\isasymLongrightarrow}\ \isavar{ent}\ \isabound{{\isasymDelta}{\isacharprime}{\kern0pt}}\ {\isacharparenleft}{\kern0pt}\isaconst{gzms}\ {\isacharparenleft}{\kern0pt}\isabound{x}\ {\isacharhash}{\kern0pt}\ \isavar{ts}{\isacharparenright}{\kern0pt}\ {\isasymdownharpoonleft}\ \isavar{b}{\isacharparenright}{\kern0pt}{\isasymrbrakk}\ {\isasymLongrightarrow}\ \isavar{ent}\ \isavar{{\isasymDelta}}\ {\isacharparenleft}{\kern0pt}\isaconst{gzms}\ \isavar{ts}\ {\isasymdownharpoonleft}\ \isavar{sAll}\ {\isacharparenleft}{\kern0pt}\isactrlbold {\isasymlambda}\isavar{b}{\isacharparenright}{\kern0pt}{\isacharparenright}{\kern0pt}}%
}%
\SNIP{Hybrids-Paper-Statements:thm:gz-bexE-fr+2-0}{%
\isakeywordONE{thm}\isamarkupfalse%
\ gz{\isacharunderscore}{\kern0pt}bexE{\isacharunderscore}{\kern0pt}fr%
\isanewline%
}%
\SNIP{Hybrids-Paper-Statements:thm:gz-bexE-fr+2-1}{%
\isa{{\isasymlbrakk}\isaconst{gsetW}\ \isavar{sS}\ \isavar{sEq}\ \isavar{sMem}\ \isavar{sAll}\ \isavar{W}\ \isavar{HS}\ \isavar{ent}{\isacharsemicolon}{\kern0pt}\ \isaconst{wfcW}\ \isavar{W}\ \isavar{{\isasymDelta}}{\isacharsemicolon}{\kern0pt}\ \isavar{ent}\ \isavar{{\isasymDelta}}\ {\isacharparenleft}{\kern0pt}\isaconst{gset{\isacharunderscore}{\kern0pt}ops{\isachardot}{\kern0pt}sBex}\ \isavar{sMem}\ \isavar{sAll}\ \isavar{a}\ \isavar{g}{\isacharparenright}{\kern0pt}{\isacharsemicolon}{\kern0pt}\ {\isasymAnd}\isabound{{\isasymDelta}{\isacharprime}{\kern0pt}}\ \isabound{x}{\isachardot}{\kern0pt}\ {\isasymlbrakk}\isaconst{wfcW}\ \isavar{W}\ \isabound{{\isasymDelta}{\isacharprime}{\kern0pt}}{\isacharsemicolon}{\kern0pt}\ {\isasymAnd}\isabound{{\isasymphi}}{\isachardot}{\kern0pt}\ \isavar{ent}\ \isavar{{\isasymDelta}}\ \isabound{{\isasymphi}}\ {\isasymLongrightarrow}\ \isavar{ent}\ \isabound{{\isasymDelta}{\isacharprime}{\kern0pt}}\ \isabound{{\isasymphi}}{\isacharsemicolon}{\kern0pt}\ \isavar{ent}\ \isabound{{\isasymDelta}{\isacharprime}{\kern0pt}}\ {\isacharparenleft}{\kern0pt}\isavar{sS}\ \isabound{x}{\isacharparenright}{\kern0pt}{\isacharsemicolon}{\kern0pt}\ \isavar{ent}\ \isabound{{\isasymDelta}{\isacharprime}{\kern0pt}}\ {\isacharparenleft}{\kern0pt}\isavar{sMem}\ \isabound{x}\ \isavar{a}{\isacharparenright}{\kern0pt}{\isacharsemicolon}{\kern0pt}\ \isavar{ent}\ \isabound{{\isasymDelta}{\isacharprime}{\kern0pt}}\ {\isacharparenleft}{\kern0pt}\isavar{g}\ \isactrlbold {\isasymcdot}\ \isabound{x}{\isacharparenright}{\kern0pt}{\isasymrbrakk}\ {\isasymLongrightarrow}\ \isavar{ent}\ \isabound{{\isasymDelta}{\isacharprime}{\kern0pt}}\ \isavar{G}{\isasymrbrakk}\ {\isasymLongrightarrow}\ \isavar{ent}\ \isavar{{\isasymDelta}}\ \isavar{G}}%
}%
\SNIP{Hybrids-Paper-Statements:thm:gz-exE-ms+2-0}{%
\isakeywordONE{thm}\isamarkupfalse%
\ gz{\isacharunderscore}{\kern0pt}exE{\isacharunderscore}{\kern0pt}ms%
\isanewline%
}%
\SNIP{Hybrids-Paper-Statements:thm:gz-exE-ms+2-1}{%
\isa{{\isasymlbrakk}\isaconst{gsetW}\ \isavar{sS}\ \isavar{sEq}\ \isavar{sMem}\ \isavar{sAll}\ \isavar{W}\ \isavar{HS}\ \isavar{ent}{\isacharsemicolon}{\kern0pt}\ \isaconst{wfcW}\ \isavar{W}\ \isavar{{\isasymDelta}}{\isacharsemicolon}{\kern0pt}\ \isavar{ent}\ \isavar{{\isasymDelta}}\ {\isacharparenleft}{\kern0pt}\isaconst{gzms}\ \isavar{ts}\ {\isasymdownharpoonleft}\ {\isacharparenleft}{\kern0pt}\isactrlbold {\isasymnot}\isavar{sAll}\ {\isacharparenleft}{\kern0pt}\isactrlbold {\isasymlambda}{\isacharparenleft}{\kern0pt}\isactrlbold {\isasymnot}\isavar{c}{\isacharparenright}{\kern0pt}{\isacharparenright}{\kern0pt}{\isacharparenright}{\kern0pt}{\isacharparenright}{\kern0pt}{\isacharsemicolon}{\kern0pt}\ {\isasymAnd}\isabound{{\isasymDelta}{\isacharprime}{\kern0pt}}\ \isabound{x}{\isachardot}{\kern0pt}\ {\isasymlbrakk}\isaconst{wfcW}\ \isavar{W}\ \isabound{{\isasymDelta}{\isacharprime}{\kern0pt}}{\isacharsemicolon}{\kern0pt}\ {\isasymAnd}\isabound{{\isasymphi}}{\isachardot}{\kern0pt}\ \isavar{ent}\ \isavar{{\isasymDelta}}\ \isabound{{\isasymphi}}\ {\isasymLongrightarrow}\ \isavar{ent}\ \isabound{{\isasymDelta}{\isacharprime}{\kern0pt}}\ \isabound{{\isasymphi}}{\isacharsemicolon}{\kern0pt}\ \isavar{ent}\ \isabound{{\isasymDelta}{\isacharprime}{\kern0pt}}\ {\isacharparenleft}{\kern0pt}\isavar{sS}\ \isabound{x}{\isacharparenright}{\kern0pt}{\isacharsemicolon}{\kern0pt}\ \isavar{ent}\ \isabound{{\isasymDelta}{\isacharprime}{\kern0pt}}\ {\isacharparenleft}{\kern0pt}\isaconst{gzms}\ {\isacharparenleft}{\kern0pt}\isabound{x}\ {\isacharhash}{\kern0pt}\ \isavar{ts}{\isacharparenright}{\kern0pt}\ {\isasymdownharpoonleft}\ \isavar{c}{\isacharparenright}{\kern0pt}{\isasymrbrakk}\ {\isasymLongrightarrow}\ \isavar{ent}\ \isabound{{\isasymDelta}{\isacharprime}{\kern0pt}}\ \isavar{G}{\isasymrbrakk}\ {\isasymLongrightarrow}\ \isavar{ent}\ \isavar{{\isasymDelta}}\ \isavar{G}}%
}%
\SNIP{Hybrids-Paper-Statements:thm:gz-exI-ms+2-0}{%
\isakeywordONE{thm}\isamarkupfalse%
\ gz{\isacharunderscore}{\kern0pt}exI{\isacharunderscore}{\kern0pt}ms%
\isanewline%
}%
\SNIP{Hybrids-Paper-Statements:thm:gz-exI-ms+2-1}{%
\isa{{\isasymlbrakk}\isaconst{gsetW}\ \isavar{sS}\ \isavar{sEq}\ \isavar{sMem}\ \isavar{sAll}\ \isavar{W}\ \isavar{HS}\ \isavar{ent}{\isacharsemicolon}{\kern0pt}\ \isavar{ent}\ \isavar{{\isasymDelta}}\ {\isacharparenleft}{\kern0pt}\isaconst{gzms}\ {\isacharparenleft}{\kern0pt}\isavar{x}\ {\isacharhash}{\kern0pt}\ \isavar{ts}{\isacharparenright}{\kern0pt}\ {\isasymdownharpoonleft}\ \isavar{c}{\isacharparenright}{\kern0pt}{\isacharsemicolon}{\kern0pt}\ \isavar{ent}\ \isavar{{\isasymDelta}}\ {\isacharparenleft}{\kern0pt}\isavar{sS}\ \isavar{x}{\isacharparenright}{\kern0pt}{\isasymrbrakk}\ {\isasymLongrightarrow}\ \isavar{ent}\ \isavar{{\isasymDelta}}\ {\isacharparenleft}{\kern0pt}\isaconst{gzms}\ \isavar{ts}\ {\isasymdownharpoonleft}\ {\isacharparenleft}{\kern0pt}\isactrlbold {\isasymnot}\isavar{sAll}\ {\isacharparenleft}{\kern0pt}\isactrlbold {\isasymlambda}{\isacharparenleft}{\kern0pt}\isactrlbold {\isasymnot}\isavar{c}{\isacharparenright}{\kern0pt}{\isacharparenright}{\kern0pt}{\isacharparenright}{\kern0pt}{\isacharparenright}{\kern0pt}}%
}%
\SNIP{Hybrids-Paper-Statements:thm:gz-ex-shape-I+2-0}{%
\isakeywordONE{thm}\isamarkupfalse%
\ gz{\isacharunderscore}{\kern0pt}ex{\isacharunderscore}{\kern0pt}shape{\isacharunderscore}{\kern0pt}I%
\isanewline%
}%
\SNIP{Hybrids-Paper-Statements:thm:gz-ex-shape-I+2-1}{%
\isa{{\isasymlbrakk}\isaconst{gsetW}\ \isavar{sS}\ \isavar{sEq}\ \isavar{sMem}\ \isavar{sAll}\ \isavar{W}\ \isavar{HS}\ \isavar{ent}{\isacharsemicolon}{\kern0pt}\ \isavar{ent}\ \isavar{{\isasymDelta}}\ {\isacharparenleft}{\kern0pt}\isaconst{bsub}\ \isavar{a}\ \isavar{c}{\isacharparenright}{\kern0pt}{\isacharsemicolon}{\kern0pt}\ \isavar{ent}\ \isavar{{\isasymDelta}}\ {\isacharparenleft}{\kern0pt}\isavar{sS}\ \isavar{a}{\isacharparenright}{\kern0pt}{\isasymrbrakk}\ {\isasymLongrightarrow}\ \isavar{ent}\ \isavar{{\isasymDelta}}\ {\isacharparenleft}{\kern0pt}\isactrlbold {\isasymnot}\isavar{sAll}\ {\isacharparenleft}{\kern0pt}\isactrlbold {\isasymlambda}{\isacharparenleft}{\kern0pt}\isactrlbold {\isasymnot}\isavar{c}{\isacharparenright}{\kern0pt}{\isacharparenright}{\kern0pt}{\isacharparenright}{\kern0pt}}%
}%
\SNIP{Hybrids-Paper-Statements:thm:gz-ex-shape-sEx+2-0}{%
\isakeywordONE{thm}\isamarkupfalse%
\ gz{\isacharunderscore}{\kern0pt}ex{\isacharunderscore}{\kern0pt}shape{\isacharunderscore}{\kern0pt}sEx%
\isanewline%
}%
\SNIP{Hybrids-Paper-Statements:thm:gz-ex-shape-sEx+2-1}{%
\isa{{\isasymlbrakk}\isaconst{gsetW}\ \isavar{sS}\ \isavar{sEq}\ \isavar{sMem}\ \isavar{sAll}\ \isavar{W}\ \isavar{HS}\ \isavar{ent}{\isacharsemicolon}{\kern0pt}\ \isavar{ent}\ \isavar{{\isasymDelta}}\ {\isacharparenleft}{\kern0pt}\isactrlbold {\isasymnot}\isavar{sAll}\ {\isacharparenleft}{\kern0pt}\isactrlbold {\isasymlambda}{\isacharparenleft}{\kern0pt}\isactrlbold {\isasymnot}\isavar{c}{\isacharparenright}{\kern0pt}{\isacharparenright}{\kern0pt}{\isacharparenright}{\kern0pt}{\isasymrbrakk}\ {\isasymLongrightarrow}\ \isavar{ent}\ \isavar{{\isasymDelta}}\ {\isacharparenleft}{\kern0pt}\isaconst{gset{\isacharunderscore}{\kern0pt}ops{\isachardot}{\kern0pt}sEx}\ \isavar{sAll}\ {\isacharparenleft}{\kern0pt}\isactrlbold {\isasymlambda}\isavar{c}{\isacharparenright}{\kern0pt}{\isacharparenright}{\kern0pt}}%
}%
\SNIP{Hybrids-Paper-Statements:thm:gz-negI-shape+2-0}{%
\isakeywordONE{thm}\isamarkupfalse%
\ gz{\isacharunderscore}{\kern0pt}negI{\isacharunderscore}{\kern0pt}shape%
\isanewline%
}%
\SNIP{Hybrids-Paper-Statements:thm:gz-negI-shape+2-1}{%
\isa{{\isasymlbrakk}\isaconst{gsetW}\ \isavar{sS}\ \isavar{sEq}\ \isavar{sMem}\ \isavar{sAll}\ \isavar{W}\ \isavar{HS}\ \isavar{ent}{\isacharsemicolon}{\kern0pt}\ \isavar{ent}\ \isavar{{\isasymDelta}}\ {\isacharparenleft}{\kern0pt}\isavar{a}\ \isactrlbold B{\isacharparenright}{\kern0pt}{\isacharsemicolon}{\kern0pt}\ \isavar{ent}\ {\isacharparenleft}{\kern0pt}\isavar{a}\ {\isasymtriangleright}\ \isavar{{\isasymDelta}}{\isacharparenright}{\kern0pt}\ \isavar{b}{\isacharsemicolon}{\kern0pt}\ \isavar{ent}\ {\isacharparenleft}{\kern0pt}\isavar{a}\ {\isasymtriangleright}\ \isavar{{\isasymDelta}}{\isacharparenright}{\kern0pt}\ {\isacharparenleft}{\kern0pt}\isactrlbold {\isasymnot}\isavar{b}{\isacharparenright}{\kern0pt}{\isasymrbrakk}\ {\isasymLongrightarrow}\ \isavar{ent}\ \isavar{{\isasymDelta}}\ {\isacharparenleft}{\kern0pt}\isactrlbold {\isasymnot}\isavar{a}{\isacharparenright}{\kern0pt}}%
}%
\SNIP{Hybrids-Paper-Statements:context:gml-rules-fin+1-0}{%
\isakeywordONE{context}\isamarkupfalse%
\ gml{\isacharunderscore}{\kern0pt}rules{\isacharunderscore}{\kern0pt}fin%
}%
\SNIP{Hybrids-Paper-Statements:thm:gml-m-finBeta+1-0}{%
\isakeywordONE{thm}\isamarkupfalse%
\ gml{\isacharunderscore}{\kern0pt}m{\isacharunderscore}{\kern0pt}finBeta%
\isanewline%
}%
\SNIP{Hybrids-Paper-Statements:thm:gml-m-finBeta+1-1}{%
\isa{{\isasymlbrakk}\isaconst{gml{\isacharunderscore}{\kern0pt}rules{\isacharunderscore}{\kern0pt}fin}\ \isavar{Ty}\ \isavar{TyEq}\ \isavar{El}\ \isavar{ElEq}\ \isavar{Mor}{\isacharsemicolon}{\kern0pt}\ \isavar{Ty}\ {\isacharparenleft}{\kern0pt}\isaconst{gmlFin}\ \isavar{k}\ {\isacharhash}{\kern0pt}\ \isavar{{\isasymGamma}}{\isacharparenright}{\kern0pt}\ \isavar{C}{\isacharsemicolon}{\kern0pt}\ \isaconst{length}\ \isavar{cs}\ {\isacharequal}{\kern0pt}\ \isavar{k}{\isacharsemicolon}{\kern0pt}\ {\isasymAnd}\isabound{m}{\isachardot}{\kern0pt}\ \isabound{m}\ {\isacharless}{\kern0pt}\ \isavar{k}\ {\isasymLongrightarrow}\ \isavar{El}\ \isavar{{\isasymGamma}}\ {\isacharparenleft}{\kern0pt}\isavar{cs}\ {\isacharbang}{\kern0pt}\ \isabound{m}{\isacharparenright}{\kern0pt}\ {\isacharparenleft}{\kern0pt}\isaconst{gml{\isacharunderscore}{\kern0pt}instT}\ {\isacharparenleft}{\kern0pt}\isaconst{gmlFinEl}\ \isavar{k}\ \isabound{m}{\isacharparenright}{\kern0pt}\ \isavar{C}{\isacharparenright}{\kern0pt}{\isacharsemicolon}{\kern0pt}\ \isavar{j}\ {\isacharless}{\kern0pt}\ \isavar{k}{\isasymrbrakk}\ {\isasymLongrightarrow}\ \isavar{ElEq}\ \isavar{{\isasymGamma}}\ {\isacharparenleft}{\kern0pt}\isaconst{gmlFinRec}\ \isavar{k}\ \isavar{C}\ \isavar{cs}\ {\isacharparenleft}{\kern0pt}\isaconst{gmlFinEl}\ \isavar{k}\ \isavar{j}{\isacharparenright}{\kern0pt}{\isacharparenright}{\kern0pt}\ {\isacharparenleft}{\kern0pt}\isavar{cs}\ {\isacharbang}{\kern0pt}\ \isavar{j}{\isacharparenright}{\kern0pt}\ {\isacharparenleft}{\kern0pt}\isaconst{gml{\isacharunderscore}{\kern0pt}instT}\ {\isacharparenleft}{\kern0pt}\isaconst{gmlFinEl}\ \isavar{k}\ \isavar{j}{\isacharparenright}{\kern0pt}\ \isavar{C}{\isacharparenright}{\kern0pt}}%
}%
\SNIP{Hybrids-Paper-Statements:thm:gml-m-hyp+1-0}{%
\isakeywordONE{thm}\isamarkupfalse%
\ gml{\isacharunderscore}{\kern0pt}m{\isacharunderscore}{\kern0pt}hyp%
\isanewline%
}%
\SNIP{Hybrids-Paper-Statements:thm:gml-m-hyp+1-1}{%
\isa{{\isasymlbrakk}\isaconst{gml{\isacharunderscore}{\kern0pt}rules{\isacharunderscore}{\kern0pt}fin}\ \isavar{Ty}\ \isavar{TyEq}\ \isavar{El}\ \isavar{ElEq}\ \isavar{Mor}{\isacharsemicolon}{\kern0pt}\ \isavar{Ty}\ \isavar{{\isasymGamma}}\ \isavar{A}{\isasymrbrakk}\ {\isasymLongrightarrow}\ \isavar{El}\ {\isacharparenleft}{\kern0pt}\isavar{A}\ {\isacharhash}{\kern0pt}\ \isavar{{\isasymGamma}}{\isacharparenright}{\kern0pt}\ {\isacharparenleft}{\kern0pt}\isaconst{gmlV}\ {\isadigit{0}}{\isacharparenright}{\kern0pt}\ {\isacharparenleft}{\kern0pt}\isaconst{gml{\isacharunderscore}{\kern0pt}liftT}\ \isavar{A}{\isacharparenright}{\kern0pt}}%
}%
\SNIP{Hybrids-Paper-Statements:thm:gml-sound-fin+1-0}{%
\isakeywordONE{thm}\isamarkupfalse%
\ gml{\isacharunderscore}{\kern0pt}sound{\isacharunderscore}{\kern0pt}fin%
\isanewline%
}%
\SNIP{Hybrids-Paper-Statements:thm:gml-sound-fin+1-1}{%
\isa{{\isasymlbrakk}\isaconst{gml{\isacharunderscore}{\kern0pt}rules{\isacharunderscore}{\kern0pt}fin}\ \isavar{Ty}\ \isavar{TyEq}\ \isavar{El}\ \isavar{ElEq}\ \isavar{Mor}{\isacharsemicolon}{\kern0pt}\ \isaconst{gml{\isacharunderscore}{\kern0pt}derF}\ \isavar{n}\ \isavar{J}{\isacharsemicolon}{\kern0pt}\ {\isasymnot}\ \isavar{n}{\isasymrbrakk}\ {\isasymLongrightarrow}\ \isaconst{gml{\isacharunderscore}{\kern0pt}rules{\isacharunderscore}{\kern0pt}fin{\isachardot}{\kern0pt}gml{\isacharunderscore}{\kern0pt}holds}\ \isavar{Ty}\ \isavar{TyEq}\ \isavar{El}\ \isavar{ElEq}\ \isavar{Mor}\ \isavar{J}}%
}%
\SNIP{Hybrids-Paper-Statements:context:gz-fp+1-0}{%
\isakeywordONE{context}\isamarkupfalse%
\ gz{\isacharunderscore}{\kern0pt}fp%
}%
\SNIP{Hybrids-Paper-Statements:thm:gml-psat-eval+1-0}{%
\isakeywordONE{thm}\isamarkupfalse%
\ gml{\isacharunderscore}{\kern0pt}psat{\isacharunderscore}{\kern0pt}eval%
\isanewline%
}%
\SNIP{Hybrids-Paper-Statements:thm:gml-psat-eval+1-1}{%
\isa{{\isasymlbrakk}\isaconst{gz{\isacharunderscore}{\kern0pt}fp}\ \isavar{mem}\ \isavar{memp}\ \isavar{mpair}\ \isavar{muni}\ \isavar{mpow}\ \isavar{mrep}\ \isavar{msep}\ \isavar{momg}\ \isavar{mch}\ \isavar{gzh}\ \isavar{gzv}{\isacharsemicolon}{\kern0pt}\ \isaconst{gzf{\isacharunderscore}{\kern0pt}frm{\isachardot}{\kern0pt}gml{\isacharunderscore}{\kern0pt}psat}\ \isavar{mem}\ \isavar{{\isasymeta}}\ \isavar{{\isasymphi}}\ \isavar{b}{\isasymrbrakk}\ {\isasymLongrightarrow}\ \isavar{gzv}\ {\isacharparenleft}{\kern0pt}{\isasymlambda}\isabound{i}{\isachardot}{\kern0pt}\ \isaconst{VS}\ {\isacharparenleft}{\kern0pt}\isavar{{\isasymeta}}\ \isabound{i}{\isacharparenright}{\kern0pt}{\isacharparenright}{\kern0pt}\ \isavar{{\isasymphi}}\ {\isacharparenleft}{\kern0pt}\isaconst{VN}\ {\isasymlbrace}\isavar{b}{\isasymrbrace}{\isacharparenright}{\kern0pt}}%
}%
\SNIP{Hybrids-Paper-Statements:thm:xv-AllF+1-0}{%
\isakeywordONE{thm}\isamarkupfalse%
\ xv{\isacharunderscore}{\kern0pt}AllF%
\isanewline%
}%
\SNIP{Hybrids-Paper-Statements:thm:xv-AllF+1-1}{%
\isa{{\isasymlbrakk}\isaconst{gz{\isacharunderscore}{\kern0pt}fp}\ \isavar{mem}\ \isavar{memp}\ \isavar{mpair}\ \isavar{muni}\ \isavar{mpow}\ \isavar{mrep}\ \isavar{msep}\ \isavar{momg}\ \isavar{mch}\ \isavar{gzh}\ \isavar{gzv}{\isacharsemicolon}{\kern0pt}\ \isavar{gzh}\ \isavar{{\isasymrho}}\ \isavar{t}\ {\isacharparenleft}{\kern0pt}\isaconst{XK}\ {\isadigit{1}}{\isadigit{5}}\ {\isacharbrackleft}{\kern0pt}{\isacharbrackright}{\kern0pt}{\isacharparenright}{\kern0pt}{\isacharsemicolon}{\kern0pt}\ \isavar{gzv}\ {\isacharparenleft}{\kern0pt}\isaconst{case{\isacharunderscore}{\kern0pt}nat}\ {\isacharparenleft}{\kern0pt}\isaconst{VS}\ \isavar{x}{\isacharparenright}{\kern0pt}\ \isavar{{\isasymrho}}{\isacharparenright}{\kern0pt}\ {\isacharparenleft}{\kern0pt}{\isacharparenleft}{\kern0pt}{\isasymupharpoonleft}\isavar{u}{\isacharparenright}{\kern0pt}\ \isactrlbold {\isasymcdot}\ \isactrlbold v\isactrlsub {\isadigit{0}}{\isacharparenright}{\kern0pt}\ {\isacharparenleft}{\kern0pt}\isaconst{VN}\ {\isasymlbrace}\isaconst{False}{\isasymrbrace}{\isacharparenright}{\kern0pt}{\isasymrbrakk}\ {\isasymLongrightarrow}\ \isavar{gzv}\ \isavar{{\isasymrho}}\ {\isacharparenleft}{\kern0pt}\isavar{t}\ \isactrlbold {\isasymcdot}\ \isavar{u}{\isacharparenright}{\kern0pt}\ {\isacharparenleft}{\kern0pt}\isaconst{VN}\ {\isasymlbrace}\isaconst{False}{\isasymrbrace}{\isacharparenright}{\kern0pt}}%
}%
\SNIP{Hybrids-Paper-Statements:thm:xv-AllT+1-0}{%
\isakeywordONE{thm}\isamarkupfalse%
\ xv{\isacharunderscore}{\kern0pt}AllT%
\isanewline%
}%
\SNIP{Hybrids-Paper-Statements:thm:xv-AllT+1-1}{%
\isa{{\isasymlbrakk}\isaconst{gz{\isacharunderscore}{\kern0pt}fp}\ \isavar{mem}\ \isavar{memp}\ \isavar{mpair}\ \isavar{muni}\ \isavar{mpow}\ \isavar{mrep}\ \isavar{msep}\ \isavar{momg}\ \isavar{mch}\ \isavar{gzh}\ \isavar{gzv}{\isacharsemicolon}{\kern0pt}\ \isavar{gzh}\ \isavar{{\isasymrho}}\ \isavar{t}\ {\isacharparenleft}{\kern0pt}\isaconst{XK}\ {\isadigit{1}}{\isadigit{5}}\ {\isacharbrackleft}{\kern0pt}{\isacharbrackright}{\kern0pt}{\isacharparenright}{\kern0pt}{\isacharsemicolon}{\kern0pt}\ {\isasymforall}\isabound{x}{\isachardot}{\kern0pt}\ \isavar{gzv}\ {\isacharparenleft}{\kern0pt}\isaconst{case{\isacharunderscore}{\kern0pt}nat}\ {\isacharparenleft}{\kern0pt}\isaconst{VS}\ \isabound{x}{\isacharparenright}{\kern0pt}\ \isavar{{\isasymrho}}{\isacharparenright}{\kern0pt}\ {\isacharparenleft}{\kern0pt}{\isacharparenleft}{\kern0pt}{\isasymupharpoonleft}\isavar{u}{\isacharparenright}{\kern0pt}\ \isactrlbold {\isasymcdot}\ \isactrlbold v\isactrlsub {\isadigit{0}}{\isacharparenright}{\kern0pt}\ {\isacharparenleft}{\kern0pt}\isaconst{VN}\ {\isasymlbrace}\isaconst{True}{\isasymrbrace}{\isacharparenright}{\kern0pt}{\isasymrbrakk}\ {\isasymLongrightarrow}\ \isavar{gzv}\ \isavar{{\isasymrho}}\ {\isacharparenleft}{\kern0pt}\isavar{t}\ \isactrlbold {\isasymcdot}\ \isavar{u}{\isacharparenright}{\kern0pt}\ {\isacharparenleft}{\kern0pt}\isaconst{VN}\ {\isasymlbrace}\isaconst{True}{\isasymrbrace}{\isacharparenright}{\kern0pt}}%
}%
\SNIP{Hybrids-Paper-Statements:thm:xv-Ch+1-0}{%
\isakeywordONE{thm}\isamarkupfalse%
\ xv{\isacharunderscore}{\kern0pt}Ch%
\isanewline%
}%
\SNIP{Hybrids-Paper-Statements:thm:xv-Ch+1-1}{%
\isa{{\isasymlbrakk}\isaconst{gz{\isacharunderscore}{\kern0pt}fp}\ \isavar{mem}\ \isavar{memp}\ \isavar{mpair}\ \isavar{muni}\ \isavar{mpow}\ \isavar{mrep}\ \isavar{msep}\ \isavar{momg}\ \isavar{mch}\ \isavar{gzh}\ \isavar{gzv}{\isacharsemicolon}{\kern0pt}\ \isavar{gzh}\ \isavar{{\isasymrho}}\ \isavar{t}\ {\isacharparenleft}{\kern0pt}\isaconst{XK}\ {\isadigit{2}}{\isadigit{3}}\ {\isacharbrackleft}{\kern0pt}{\isacharbrackright}{\kern0pt}{\isacharparenright}{\kern0pt}{\isacharsemicolon}{\kern0pt}\ {\isasymforall}\isabound{x}{\isachardot}{\kern0pt}\ \isavar{gzv}\ {\isacharparenleft}{\kern0pt}\isaconst{case{\isacharunderscore}{\kern0pt}nat}\ {\isacharparenleft}{\kern0pt}\isaconst{VS}\ \isabound{x}{\isacharparenright}{\kern0pt}\ \isavar{{\isasymrho}}{\isacharparenright}{\kern0pt}\ {\isacharparenleft}{\kern0pt}{\isacharparenleft}{\kern0pt}{\isasymupharpoonleft}\isavar{u}{\isacharparenright}{\kern0pt}\ \isactrlbold {\isasymcdot}\ \isactrlbold v\isactrlsub {\isadigit{0}}{\isacharparenright}{\kern0pt}\ {\isacharparenleft}{\kern0pt}\isaconst{VN}\ {\isasymlbrace}\isavar{P}\ \isabound{x}{\isasymrbrace}{\isacharparenright}{\kern0pt}{\isacharsemicolon}{\kern0pt}\ \isavar{P}\ \isavar{x{\isadigit{0}}{\isachardot}{\kern0pt}{\isadigit{0}}}{\isasymrbrakk}\ {\isasymLongrightarrow}\ \isavar{gzv}\ \isavar{{\isasymrho}}\ {\isacharparenleft}{\kern0pt}\isavar{t}\ \isactrlbold {\isasymcdot}\ \isavar{u}{\isacharparenright}{\kern0pt}\ {\isacharparenleft}{\kern0pt}\isaconst{VS}\ {\isacharparenleft}{\kern0pt}\isavar{mch}\ \isavar{P}{\isacharparenright}{\kern0pt}{\isacharparenright}{\kern0pt}}%
}%
\SNIP{Hybrids-Paper-Statements:thm:xv-Rep+1-0}{%
\isakeywordONE{thm}\isamarkupfalse%
\ xv{\isacharunderscore}{\kern0pt}Rep%
\isanewline%
}%
\SNIP{Hybrids-Paper-Statements:thm:xv-Rep+1-1}{%
\isa{{\isasymlbrakk}\isaconst{gz{\isacharunderscore}{\kern0pt}fp}\ \isavar{mem}\ \isavar{memp}\ \isavar{mpair}\ \isavar{muni}\ \isavar{mpow}\ \isavar{mrep}\ \isavar{msep}\ \isavar{momg}\ \isavar{mch}\ \isavar{gzh}\ \isavar{gzv}{\isacharsemicolon}{\kern0pt}\ \isavar{gzh}\ \isavar{{\isasymrho}}\ \isavar{t}\ {\isacharparenleft}{\kern0pt}\isaconst{XK}\ {\isadigit{2}}{\isadigit{1}}\ {\isacharbrackleft}{\kern0pt}\isavar{a}{\isacharbrackright}{\kern0pt}{\isacharparenright}{\kern0pt}{\isacharsemicolon}{\kern0pt}\ \isavar{gzv}\ \isavar{{\isasymrho}}\ \isavar{a}\ {\isacharparenleft}{\kern0pt}\isaconst{VS}\ \isavar{A}{\isacharparenright}{\kern0pt}{\isacharsemicolon}{\kern0pt}\ {\isasymforall}\isabound{x}{\isachardot}{\kern0pt}\ \isavar{mem}\ \isabound{x}\ \isavar{A}\ {\isasymlongrightarrow}\ \isavar{gzv}\ {\isacharparenleft}{\kern0pt}\isaconst{case{\isacharunderscore}{\kern0pt}nat}\ {\isacharparenleft}{\kern0pt}\isaconst{VS}\ \isabound{x}{\isacharparenright}{\kern0pt}\ \isavar{{\isasymrho}}{\isacharparenright}{\kern0pt}\ {\isacharparenleft}{\kern0pt}{\isacharparenleft}{\kern0pt}{\isasymupharpoonleft}\isavar{u}{\isacharparenright}{\kern0pt}\ \isactrlbold {\isasymcdot}\ \isactrlbold v\isactrlsub {\isadigit{0}}{\isacharparenright}{\kern0pt}\ {\isacharparenleft}{\kern0pt}\isaconst{VS}\ {\isacharparenleft}{\kern0pt}\isavar{F}\ \isabound{x}{\isacharparenright}{\kern0pt}{\isacharparenright}{\kern0pt}{\isacharsemicolon}{\kern0pt}\ {\isasymforall}\isabound{x}{\isachardot}{\kern0pt}\ {\isasymnot}\ \isavar{mem}\ \isabound{x}\ \isavar{A}\ {\isasymlongrightarrow}\ \isavar{F}\ \isabound{x}\ {\isacharequal}{\kern0pt}\ \isabound{x}{\isasymrbrakk}\ {\isasymLongrightarrow}\ \isavar{gzv}\ \isavar{{\isasymrho}}\ {\isacharparenleft}{\kern0pt}\isavar{t}\ \isactrlbold {\isasymcdot}\ \isavar{u}{\isacharparenright}{\kern0pt}\ {\isacharparenleft}{\kern0pt}\isaconst{VS}\ {\isacharparenleft}{\kern0pt}\isavar{mrep}\ \isavar{A}\ \isavar{F}{\isacharparenright}{\kern0pt}{\isacharparenright}{\kern0pt}}%
}%
\SNIP{Hybrids-Paper-Statements:thm:xv-Sep+1-0}{%
\isakeywordONE{thm}\isamarkupfalse%
\ xv{\isacharunderscore}{\kern0pt}Sep%
\isanewline%
}%
\SNIP{Hybrids-Paper-Statements:thm:xv-Sep+1-1}{%
\isa{{\isasymlbrakk}\isaconst{gz{\isacharunderscore}{\kern0pt}fp}\ \isavar{mem}\ \isavar{memp}\ \isavar{mpair}\ \isavar{muni}\ \isavar{mpow}\ \isavar{mrep}\ \isavar{msep}\ \isavar{momg}\ \isavar{mch}\ \isavar{gzh}\ \isavar{gzv}{\isacharsemicolon}{\kern0pt}\ \isavar{gzh}\ \isavar{{\isasymrho}}\ \isavar{t}\ {\isacharparenleft}{\kern0pt}\isaconst{XK}\ {\isadigit{2}}{\isadigit{0}}\ {\isacharbrackleft}{\kern0pt}\isavar{a}{\isacharbrackright}{\kern0pt}{\isacharparenright}{\kern0pt}{\isacharsemicolon}{\kern0pt}\ \isavar{gzv}\ \isavar{{\isasymrho}}\ \isavar{a}\ {\isacharparenleft}{\kern0pt}\isaconst{VS}\ \isavar{A}{\isacharparenright}{\kern0pt}{\isacharsemicolon}{\kern0pt}\ {\isasymforall}\isabound{x}{\isachardot}{\kern0pt}\ \isavar{mem}\ \isabound{x}\ \isavar{A}\ {\isasymlongrightarrow}\ \isavar{gzv}\ {\isacharparenleft}{\kern0pt}\isaconst{case{\isacharunderscore}{\kern0pt}nat}\ {\isacharparenleft}{\kern0pt}\isaconst{VS}\ \isabound{x}{\isacharparenright}{\kern0pt}\ \isavar{{\isasymrho}}{\isacharparenright}{\kern0pt}\ {\isacharparenleft}{\kern0pt}{\isacharparenleft}{\kern0pt}{\isasymupharpoonleft}\isavar{u}{\isacharparenright}{\kern0pt}\ \isactrlbold {\isasymcdot}\ \isactrlbold v\isactrlsub {\isadigit{0}}{\isacharparenright}{\kern0pt}\ {\isacharparenleft}{\kern0pt}\isaconst{VN}\ {\isasymlbrace}\isavar{P}\ \isabound{x}{\isasymrbrace}{\isacharparenright}{\kern0pt}{\isacharsemicolon}{\kern0pt}\ {\isasymforall}\isabound{x}{\isachardot}{\kern0pt}\ {\isasymnot}\ \isavar{mem}\ \isabound{x}\ \isavar{A}\ {\isasymlongrightarrow}\ {\isasymnot}\ \isavar{P}\ \isabound{x}{\isasymrbrakk}\ {\isasymLongrightarrow}\ \isavar{gzv}\ \isavar{{\isasymrho}}\ {\isacharparenleft}{\kern0pt}\isavar{t}\ \isactrlbold {\isasymcdot}\ \isavar{u}{\isacharparenright}{\kern0pt}\ {\isacharparenleft}{\kern0pt}\isaconst{VS}\ {\isacharparenleft}{\kern0pt}\isavar{msep}\ \isavar{A}\ \isavar{P}{\isacharparenright}{\kern0pt}{\isacharparenright}{\kern0pt}}%
}%
\SNIP{Hybrids-Paper-Statements:context:gzf-evalA+5-0}{%
\isakeywordONE{context}\isamarkupfalse%
\ gzf{\isacharunderscore}{\kern0pt}evalA%
}%
\SNIP{Hybrids-Paper-Statements:thm:gml-psat-unique+1-0}{%
\isakeywordONE{thm}\isamarkupfalse%
\ gml{\isacharunderscore}{\kern0pt}psat{\isacharunderscore}{\kern0pt}unique%
\isanewline%
}%
\SNIP{Hybrids-Paper-Statements:thm:gml-psat-unique+1-1}{%
\isa{{\isasymlbrakk}\isaconst{gzf{\isacharunderscore}{\kern0pt}evalA}\ \isavar{mem}\ \isavar{memp}\ \isavar{mpair}\ \isavar{muni}\ \isavar{mpow}\ \isavar{mrep}\ \isavar{msep}\ \isavar{momg}\ \isavar{mch}\ \isavar{gzh}\ \isavar{gzv}{\isacharsemicolon}{\kern0pt}\ \isaconst{gzf{\isacharunderscore}{\kern0pt}frm{\isachardot}{\kern0pt}gml{\isacharunderscore}{\kern0pt}psat}\ \isavar{mem}\ \isavar{{\isasymeta}}\ \isavar{{\isasymphi}}\ \isavar{b}{\isacharsemicolon}{\kern0pt}\ \isaconst{gzf{\isacharunderscore}{\kern0pt}frm{\isachardot}{\kern0pt}gml{\isacharunderscore}{\kern0pt}psat}\ \isavar{mem}\ \isavar{{\isasymeta}}\ \isavar{{\isasymphi}}\ \isavar{b{\isacharprime}{\kern0pt}}{\isasymrbrakk}\ {\isasymLongrightarrow}\ \isavar{b}\ {\isacharequal}{\kern0pt}\ \isavar{b{\isacharprime}{\kern0pt}}}%
}%
\SNIP{Hybrids-Paper-Statements:thm:gml-u-ctx-consistent+1-0}{%
\isakeywordONE{thm}\isamarkupfalse%
\ gml{\isacharunderscore}{\kern0pt}u{\isacharunderscore}{\kern0pt}ctx{\isacharunderscore}{\kern0pt}consistent%
\isanewline%
}%
\SNIP{Hybrids-Paper-Statements:thm:gml-u-ctx-consistent+1-1}{%
\isa{{\isasymlbrakk}\isaconst{gzf{\isacharunderscore}{\kern0pt}evalA}\ \isavar{mem}\ \isavar{memp}\ \isavar{mpair}\ \isavar{muni}\ \isavar{mpow}\ \isavar{mrep}\ \isavar{msep}\ \isavar{momg}\ \isavar{mch}\ \isavar{gzh}\ \isavar{gzv}{\isacharsemicolon}{\kern0pt}\ \isaconst{gzf{\isacharunderscore}{\kern0pt}frm{\isachardot}{\kern0pt}gml{\isacharunderscore}{\kern0pt}psat}\ \isavar{mem}\ \isavar{{\isasymeta}}\ \isavar{F}\ \isaconst{True}{\isasymrbrakk}\ {\isasymLongrightarrow}\ {\isasymnot}\ \isaconst{gzf{\isacharunderscore}{\kern0pt}evalA{\isachardot}{\kern0pt}gzJW}\ \isavar{gzv}\ {\isacharbraceleft}{\kern0pt}{\isacharbar}{\kern0pt}\isaconst{gzS}\ \isactrlbold v\isactrlsub {\isadigit{0}}{\isacharcomma}{\kern0pt}\ \isavar{F}{\isacharbar}{\kern0pt}{\isacharbraceright}{\kern0pt}\ {\isacharparenleft}{\kern0pt}\isactrlbold {\isadigit{0}}\ \isactrlbold {\isacharequal}{\kern0pt}\ \isactrlbold {\isadigit{1}}{\isacharparenright}{\kern0pt}}%
}%
\SNIP{Hybrids-Paper-Statements:thm:gtg-A-true+1-0}{%
\isakeywordONE{thm}\isamarkupfalse%
\ gtg{\isacharunderscore}{\kern0pt}A{\isacharunderscore}{\kern0pt}true%
\isanewline%
}%
\SNIP{Hybrids-Paper-Statements:thm:gtg-A-true+1-1}{%
\isa{{\isasymlbrakk}\isaconst{gzf{\isacharunderscore}{\kern0pt}evalA}\ \isavar{mem}\ \isavar{memp}\ \isavar{mpair}\ \isavar{muni}\ \isavar{mpow}\ \isavar{mrep}\ \isavar{msep}\ \isavar{momg}\ \isavar{mch}\ \isavar{gzh}\ \isavar{gzv}{\isacharsemicolon}{\kern0pt}\ \isaconst{gtg{\isacharunderscore}{\kern0pt}axA}\ \isavar{mem}{\isasymrbrakk}\ {\isasymLongrightarrow}\ \isavar{gzv}\ \isavar{{\isasymrho}}\ {\isacharparenleft}{\kern0pt}\isaconst{gset{\isacharunderscore}{\kern0pt}ops{\isachardot}{\kern0pt}gtg{\isacharunderscore}{\kern0pt}A}\ \isaconst{gzEq}\ \isaconst{gzMem}\ \isaconst{gzAll}{\isacharparenright}{\kern0pt}\ {\isacharparenleft}{\kern0pt}\isaconst{VN}\ {\isasymlbrace}\isaconst{True}{\isasymrbrace}{\isacharparenright}{\kern0pt}}%
}%
\SNIP{Hybrids-Paper-Statements:thm:gtg-A-true-rev1+1-0}{%
\isakeywordONE{thm}\isamarkupfalse%
\ gtg{\isacharunderscore}{\kern0pt}A{\isacharunderscore}{\kern0pt}true{\isacharunderscore}{\kern0pt}rev{\isadigit{1}}%
\isanewline%
}%
\SNIP{Hybrids-Paper-Statements:thm:gtg-A-true-rev1+1-1}{%
\isa{{\isasymlbrakk}\isaconst{gzf{\isacharunderscore}{\kern0pt}evalA}\ \isavar{mem}\ \isavar{memp}\ \isavar{mpair}\ \isavar{muni}\ \isavar{mpow}\ \isavar{mrep}\ \isavar{msep}\ \isavar{momg}\ \isavar{mch}\ \isavar{gzh}\ \isavar{gzv}{\isacharsemicolon}{\kern0pt}\ \isavar{gzv}\ {\isacharparenleft}{\kern0pt}{\isasymlambda}\isabound{i}{\isachardot}{\kern0pt}\ \isaconst{VS}\ {\isacharparenleft}{\kern0pt}\isavar{{\isasymeta}}\ \isabound{i}{\isacharparenright}{\kern0pt}{\isacharparenright}{\kern0pt}\ {\isacharparenleft}{\kern0pt}\isaconst{gset{\isacharunderscore}{\kern0pt}ops{\isachardot}{\kern0pt}gtg{\isacharunderscore}{\kern0pt}A}\ \isaconst{gzEq}\ \isaconst{gzMem}\ \isaconst{gzAll}{\isacharparenright}{\kern0pt}\ {\isacharparenleft}{\kern0pt}\isaconst{VN}\ {\isasymlbrace}\isaconst{True}{\isasymrbrace}{\isacharparenright}{\kern0pt}{\isasymrbrakk}\ {\isasymLongrightarrow}\ {\isasymexists}\isabound{u}{\isachardot}{\kern0pt}\ \isaconst{gzf{\isacharunderscore}{\kern0pt}frm{\isachardot}{\kern0pt}gml{\isacharunderscore}{\kern0pt}psat}\ \isavar{mem}\ {\isacharparenleft}{\kern0pt}{\isasymlambda}{\isacharunderscore}{\kern0pt}{\isachardot}{\kern0pt}\ \isabound{u}{\isacharparenright}{\kern0pt}\ \isaconst{gml{\isacharunderscore}{\kern0pt}uZ}\ \isaconst{True}}%
}%
\SNIP{Hybrids-Paper-Statements:thm:gtg-T-true+1-0}{%
\isakeywordONE{thm}\isamarkupfalse%
\ gtg{\isacharunderscore}{\kern0pt}T{\isacharunderscore}{\kern0pt}true%
\isanewline%
}%
\SNIP{Hybrids-Paper-Statements:thm:gtg-T-true+1-1}{%
\isa{{\isasymlbrakk}\isaconst{gzf{\isacharunderscore}{\kern0pt}evalA}\ \isavar{mem}\ \isavar{memp}\ \isavar{mpair}\ \isavar{muni}\ \isavar{mpow}\ \isavar{mrep}\ \isavar{msep}\ \isavar{momg}\ \isavar{mch}\ \isavar{gzh}\ \isavar{gzv}{\isacharsemicolon}{\kern0pt}\ \isaconst{gtg{\isacharunderscore}{\kern0pt}chain}\ \isavar{mem}\ {\isacharparenleft}{\kern0pt}\isaconst{Suc}\ \isavar{k}{\isacharparenright}{\kern0pt}{\isasymrbrakk}\ {\isasymLongrightarrow}\ \isavar{gzv}\ \isavar{{\isasymrho}}\ {\isacharparenleft}{\kern0pt}\isaconst{gset{\isacharunderscore}{\kern0pt}ops{\isachardot}{\kern0pt}gtg{\isacharunderscore}{\kern0pt}T}\ \isaconst{gzEq}\ \isaconst{gzMem}\ \isaconst{gzAll}\ \isavar{k}{\isacharparenright}{\kern0pt}\ {\isacharparenleft}{\kern0pt}\isaconst{VN}\ {\isasymlbrace}\isaconst{True}{\isasymrbrace}{\isacharparenright}{\kern0pt}}%
}%
\SNIP{Hybrids-Paper-Statements:thm:gtg-T-true-rev1+1-0}{%
\isakeywordONE{thm}\isamarkupfalse%
\ gtg{\isacharunderscore}{\kern0pt}T{\isacharunderscore}{\kern0pt}true{\isacharunderscore}{\kern0pt}rev{\isadigit{1}}%
\isanewline%
}%
\SNIP{Hybrids-Paper-Statements:thm:gtg-T-true-rev1+1-1}{%
\isa{{\isasymlbrakk}\isaconst{gzf{\isacharunderscore}{\kern0pt}evalA}\ \isavar{mem}\ \isavar{memp}\ \isavar{mpair}\ \isavar{muni}\ \isavar{mpow}\ \isavar{mrep}\ \isavar{msep}\ \isavar{momg}\ \isavar{mch}\ \isavar{gzh}\ \isavar{gzv}{\isacharsemicolon}{\kern0pt}\ \isavar{gzv}\ {\isacharparenleft}{\kern0pt}{\isasymlambda}\isabound{i}{\isachardot}{\kern0pt}\ \isaconst{VS}\ {\isacharparenleft}{\kern0pt}\isavar{{\isasymeta}}\ \isabound{i}{\isacharparenright}{\kern0pt}{\isacharparenright}{\kern0pt}\ {\isacharparenleft}{\kern0pt}\isaconst{gset{\isacharunderscore}{\kern0pt}ops{\isachardot}{\kern0pt}gtg{\isacharunderscore}{\kern0pt}T}\ \isaconst{gzEq}\ \isaconst{gzMem}\ \isaconst{gzAll}\ \isavar{k}{\isacharparenright}{\kern0pt}\ {\isacharparenleft}{\kern0pt}\isaconst{VN}\ {\isasymlbrace}\isaconst{True}{\isasymrbrace}{\isacharparenright}{\kern0pt}{\isasymrbrakk}\ {\isasymLongrightarrow}\ {\isasymexists}\isabound{u}{\isachardot}{\kern0pt}\ \isaconst{gzf{\isacharunderscore}{\kern0pt}frm{\isachardot}{\kern0pt}gml{\isacharunderscore}{\kern0pt}psat}\ \isavar{mem}\ {\isacharparenleft}{\kern0pt}{\isasymlambda}{\isacharunderscore}{\kern0pt}{\isachardot}{\kern0pt}\ \isabound{u}{\isacharparenright}{\kern0pt}\ \isaconst{gml{\isacharunderscore}{\kern0pt}uZ}\ \isaconst{True}}%
}%
\SNIP{Hybrids-Paper-Statements:thm:gtg-exUF-rev+1-0}{%
\isakeywordONE{thm}\isamarkupfalse%
\ gtg{\isacharunderscore}{\kern0pt}exUF{\isacharunderscore}{\kern0pt}rev%
\isanewline%
}%
\SNIP{Hybrids-Paper-Statements:thm:gtg-exUF-rev+1-1}{%
\isa{{\isasymlbrakk}\isaconst{gzf{\isacharunderscore}{\kern0pt}evalA}\ \isavar{mem}\ \isavar{memp}\ \isavar{mpair}\ \isavar{muni}\ \isavar{mpow}\ \isavar{mrep}\ \isavar{msep}\ \isavar{momg}\ \isavar{mch}\ \isavar{gzh}\ \isavar{gzv}{\isacharsemicolon}{\kern0pt}\ \isavar{gzv}\ {\isacharparenleft}{\kern0pt}{\isasymlambda}\isabound{i}{\isachardot}{\kern0pt}\ \isaconst{VS}\ {\isacharparenleft}{\kern0pt}\isavar{{\isasymeta}}\ \isabound{i}{\isacharparenright}{\kern0pt}{\isacharparenright}{\kern0pt}\ \isaconst{gtg{\isacharunderscore}{\kern0pt}exUF}\ {\isacharparenleft}{\kern0pt}\isaconst{VN}\ {\isasymlbrace}\isaconst{True}{\isasymrbrace}{\isacharparenright}{\kern0pt}{\isasymrbrakk}\ {\isasymLongrightarrow}\ {\isasymexists}\isabound{{\isasymeta}{\isacharprime}{\kern0pt}}{\isachardot}{\kern0pt}\ \isaconst{gzf{\isacharunderscore}{\kern0pt}frm{\isachardot}{\kern0pt}gml{\isacharunderscore}{\kern0pt}psat}\ \isavar{mem}\ \isabound{{\isasymeta}{\isacharprime}{\kern0pt}}\ \isaconst{gml{\isacharunderscore}{\kern0pt}uZF}\ \isaconst{True}}%
}%
\SNIP{Hybrids-Paper-Statements:thm:gzJW-D+2-0}{%
\isakeywordONE{thm}\isamarkupfalse%
\ gzJW{\isacharunderscore}{\kern0pt}D%
\isanewline%
}%
\SNIP{Hybrids-Paper-Statements:thm:gzJW-D+2-1}{%
\isa{{\isasymlbrakk}\isaconst{gzf{\isacharunderscore}{\kern0pt}evalA}\ \isavar{mem}\ \isavar{memp}\ \isavar{mpair}\ \isavar{muni}\ \isavar{mpow}\ \isavar{mrep}\ \isavar{msep}\ \isavar{momg}\ \isavar{mch}\ \isavar{gzh}\ \isavar{gzv}{\isacharsemicolon}{\kern0pt}\ \isaconst{gzf{\isacharunderscore}{\kern0pt}evalA{\isachardot}{\kern0pt}gzJW}\ \isavar{gzv}\ \isavar{{\isasymGamma}}\ \isavar{c}{\isacharsemicolon}{\kern0pt}\ {\isasymforall}\isabound{v}{\isachardot}{\kern0pt}\ \isaconst{wftx}\ \isaconst{gzE}\ {\isacharparenleft}{\kern0pt}\isavar{{\isasymsigma}}\ \isabound{v}{\isacharparenright}{\kern0pt}{\isacharsemicolon}{\kern0pt}\ {\isasymAnd}\isabound{h}{\isachardot}{\kern0pt}\ \isabound{h}\ {\isacharbar}{\kern0pt}{\isasymin}{\isacharbar}{\kern0pt}\ \isavar{{\isasymGamma}}\ {\isasymLongrightarrow}\ \isavar{gzv}\ \isavar{{\isasymrho}}\ {\isacharparenleft}{\kern0pt}\isavar{{\isasymsigma}}\ {\isasymdownharpoonleft}\ \isabound{h}{\isacharparenright}{\kern0pt}\ {\isacharparenleft}{\kern0pt}\isaconst{VN}\ {\isasymlbrace}\isaconst{True}{\isasymrbrace}{\isacharparenright}{\kern0pt}{\isasymrbrakk}\ {\isasymLongrightarrow}\ \isavar{gzv}\ \isavar{{\isasymrho}}\ {\isacharparenleft}{\kern0pt}\isavar{{\isasymsigma}}\ {\isasymdownharpoonleft}\ \isavar{c}{\isacharparenright}{\kern0pt}\ {\isacharparenleft}{\kern0pt}\isaconst{VN}\ {\isasymlbrace}\isaconst{True}{\isasymrbrace}{\isacharparenright}{\kern0pt}}%
}%
\SNIP{Hybrids-Paper-Statements:thm:gzJW-consistent+2-0}{%
\isakeywordONE{thm}\isamarkupfalse%
\ gzJW{\isacharunderscore}{\kern0pt}consistent%
\isanewline%
}%
\SNIP{Hybrids-Paper-Statements:thm:gzJW-consistent+2-1}{%
\isa{\isaconst{gzf{\isacharunderscore}{\kern0pt}evalA}\ \isavar{mem}\ \isavar{memp}\ \isavar{mpair}\ \isavar{muni}\ \isavar{mpow}\ \isavar{mrep}\ \isavar{msep}\ \isavar{momg}\ \isavar{mch}\ \isavar{gzh}\ \isavar{gzv}\ {\isasymLongrightarrow}\ {\isasymnot}\ \isaconst{gzf{\isacharunderscore}{\kern0pt}evalA{\isachardot}{\kern0pt}gzJW}\ \isavar{gzv}\ {\isacharbraceleft}{\kern0pt}{\isacharbar}{\kern0pt}{\isacharbar}{\kern0pt}{\isacharbraceright}{\kern0pt}\ {\isacharparenleft}{\kern0pt}\isactrlbold {\isadigit{0}}\ \isactrlbold {\isacharequal}{\kern0pt}\ \isactrlbold {\isadigit{1}}{\isacharparenright}{\kern0pt}}%
}%
\SNIP{Hybrids-Paper-Statements:thm:gzJW-gcalc-sig-nind+2-0}{%
\isakeywordONE{thm}\isamarkupfalse%
\ gzJW{\isacharunderscore}{\kern0pt}gcalc{\isacharunderscore}{\kern0pt}sig{\isacharunderscore}{\kern0pt}nind%
\isanewline%
}%
\SNIP{Hybrids-Paper-Statements:thm:gzJW-gcalc-sig-nind+2-1}{%
\isa{\isaconst{gzf{\isacharunderscore}{\kern0pt}evalA}\ \isavar{mem}\ \isavar{memp}\ \isavar{mpair}\ \isavar{muni}\ \isavar{mpow}\ \isavar{mrep}\ \isavar{msep}\ \isavar{momg}\ \isavar{mch}\ \isavar{gzh}\ \isavar{gzv}\ {\isasymLongrightarrow}\ \isaconst{gcalc{\isacharunderscore}{\kern0pt}sig{\isacharunderscore}{\kern0pt}nind}\ {\isacharparenleft}{\kern0pt}\isaconst{wftx}\ \isaconst{gzE}{\isacharparenright}{\kern0pt}\ {\isacharparenleft}{\kern0pt}\isaconst{hstepx}\ \isaconst{gzE}{\isacharparenright}{\kern0pt}\ {\isacharparenleft}{\kern0pt}\isaconst{gzf{\isacharunderscore}{\kern0pt}evalA{\isachardot}{\kern0pt}gzJW}\ \isavar{gzv}{\isacharparenright}{\kern0pt}}%
}%
\SNIP{Hybrids-Paper-Statements:thm:gzJW-gs-sati+2-0}{%
\isakeywordONE{thm}\isamarkupfalse%
\ gzJW{\isacharunderscore}{\kern0pt}gs{\isacharunderscore}{\kern0pt}sati%
\isanewline%
}%
\SNIP{Hybrids-Paper-Statements:thm:gzJW-gs-sati+2-1}{%
\isa{{\isasymlbrakk}\isaconst{gzf{\isacharunderscore}{\kern0pt}evalA}\ \isavar{mem}\ \isavar{memp}\ \isavar{mpair}\ \isavar{muni}\ \isavar{mpow}\ \isavar{mrep}\ \isavar{msep}\ \isavar{momg}\ \isavar{mch}\ \isavar{gzh}\ \isavar{gzv}{\isacharsemicolon}{\kern0pt}\ \isaconst{gzf{\isacharunderscore}{\kern0pt}evalA{\isachardot}{\kern0pt}gzJW}\ \isavar{gzv}\ \isavar{{\isasymGamma}}\ {\isacharparenleft}{\kern0pt}\isaconst{gzAll}\ {\isacharparenleft}{\kern0pt}\isactrlbold {\isasymlambda}{\isacharparenleft}{\kern0pt}{\isacharparenleft}{\kern0pt}{\isasymupharpoonleft}\isavar{f}{\isacharparenright}{\kern0pt}\ \isactrlbold {\isasymcdot}\ \isactrlbold v\isactrlsub {\isadigit{0}}\ \isactrlbold B{\isacharparenright}{\kern0pt}{\isacharparenright}{\kern0pt}{\isacharparenright}{\kern0pt}{\isasymrbrakk}\ {\isasymLongrightarrow}\ \isaconst{gzf{\isacharunderscore}{\kern0pt}evalA{\isachardot}{\kern0pt}gzJW}\ \isavar{gzv}\ \isavar{{\isasymGamma}}\ {\isacharparenleft}{\kern0pt}\isaconst{gzAll}\ \isavar{f}\ \isactrlbold B{\isacharparenright}{\kern0pt}}%
}%
\SNIP{Hybrids-Paper-Statements:thm:gzJW-gs-sep-memD-w+2-0}{%
\isakeywordONE{thm}\isamarkupfalse%
\ gzJW{\isacharunderscore}{\kern0pt}gs{\isacharunderscore}{\kern0pt}sep{\isacharunderscore}{\kern0pt}memD{\isacharunderscore}{\kern0pt}w%
\isanewline%
}%
\SNIP{Hybrids-Paper-Statements:thm:gzJW-gs-sep-memD-w+2-1}{%
\isa{{\isasymlbrakk}\isaconst{gzf{\isacharunderscore}{\kern0pt}evalA}\ \isavar{mem}\ \isavar{memp}\ \isavar{mpair}\ \isavar{muni}\ \isavar{mpow}\ \isavar{mrep}\ \isavar{msep}\ \isavar{momg}\ \isavar{mch}\ \isavar{gzh}\ \isavar{gzv}{\isacharsemicolon}{\kern0pt}\ \isaconst{gzw{\isacharunderscore}{\kern0pt}sepA}\ \isavar{mem}\ \isavar{memp}\ \isavar{mpair}\ \isavar{muni}\ \isavar{mpow}\ \isavar{mrep}\ \isavar{msep}\ \isavar{momg}\ \isavar{mch}\ \isavar{gzh}\ \isavar{gzv}{\isacharsemicolon}{\kern0pt}\ \isaconst{gzf{\isacharunderscore}{\kern0pt}evalA{\isachardot}{\kern0pt}gzJW}\ \isavar{gzv}\ \isavar{{\isasymGamma}}\ {\isacharparenleft}{\kern0pt}\isaconst{gzS}\ \isavar{a}{\isacharparenright}{\kern0pt}{\isacharsemicolon}{\kern0pt}\ \isaconst{gzf{\isacharunderscore}{\kern0pt}evalA{\isachardot}{\kern0pt}gzJW}\ \isavar{gzv}\ \isavar{{\isasymGamma}}\ {\isacharparenleft}{\kern0pt}\isaconst{gset{\isacharunderscore}{\kern0pt}ops{\isachardot}{\kern0pt}sBall}\ \isaconst{gzMem}\ \isaconst{gzAll}\ \isavar{a}\ {\isacharparenleft}{\kern0pt}\isactrlbold {\isasymlambda}{\isacharparenleft}{\kern0pt}{\isacharparenleft}{\kern0pt}{\isasymupharpoonleft}\isavar{f}{\isacharparenright}{\kern0pt}\ \isactrlbold {\isasymcdot}\ \isactrlbold v\isactrlsub {\isadigit{0}}\ \isactrlbold B{\isacharparenright}{\kern0pt}{\isacharparenright}{\kern0pt}{\isacharparenright}{\kern0pt}{\isacharsemicolon}{\kern0pt}\ \isaconst{gzf{\isacharunderscore}{\kern0pt}evalA{\isachardot}{\kern0pt}gzJW}\ \isavar{gzv}\ \isavar{{\isasymGamma}}\ {\isacharparenleft}{\kern0pt}\isaconst{gzMem}\ \isavar{x}\ {\isacharparenleft}{\kern0pt}\isaconst{gzSep}\ \isavar{a}\ \isavar{f}{\isacharparenright}{\kern0pt}{\isacharparenright}{\kern0pt}{\isasymrbrakk}\ {\isasymLongrightarrow}\ \isaconst{gzf{\isacharunderscore}{\kern0pt}evalA{\isachardot}{\kern0pt}gzJW}\ \isavar{gzv}\ \isavar{{\isasymGamma}}\ {\isacharparenleft}{\kern0pt}\isaconst{gzMem}\ \isavar{x}\ \isavar{a}\ \isactrlbold {\isasymand}\ \isavar{f}\ \isactrlbold {\isasymcdot}\ \isavar{x}{\isacharparenright}{\kern0pt}}%
}%
\SNIP{Hybrids-Paper-Statements:thm:gzJW-gzfW-w+2-0}{%
\isakeywordONE{thm}\isamarkupfalse%
\ gzJW{\isacharunderscore}{\kern0pt}gzfW{\isacharunderscore}{\kern0pt}w%
\isanewline%
}%
\SNIP{Hybrids-Paper-Statements:thm:gzJW-gzfW-w+2-1}{%
\isa{{\isasymlbrakk}\isaconst{gzf{\isacharunderscore}{\kern0pt}evalA}\ \isavar{mem}\ \isavar{memp}\ \isavar{mpair}\ \isavar{muni}\ \isavar{mpow}\ \isavar{mrep}\ \isavar{msep}\ \isavar{momg}\ \isavar{mch}\ \isavar{gzh}\ \isavar{gzv}{\isacharsemicolon}{\kern0pt}\ \isaconst{gz{\isacharunderscore}{\kern0pt}fpmodel}\ \isavar{mem}\ \isavar{memp}\ \isavar{mpair}\ \isavar{muni}\ \isavar{mpow}\ \isavar{mrep}\ \isavar{msep}\ \isavar{momg}\ \isavar{mch}\ \isavar{gzh}\ \isavar{gzv}{\isasymrbrakk}\ {\isasymLongrightarrow}\ \isaconst{gzfW}\ \isaconst{gzS}\ \isaconst{gzEq}\ \isaconst{gzMem}\ \isaconst{gzAll}\ {\isacharparenleft}{\kern0pt}\isaconst{wftx}\ \isaconst{gzE}{\isacharparenright}{\kern0pt}\ {\isacharparenleft}{\kern0pt}\isaconst{hstepx}\ \isaconst{gzE}{\isacharparenright}{\kern0pt}\ {\isacharparenleft}{\kern0pt}\isaconst{gzf{\isacharunderscore}{\kern0pt}evalA{\isachardot}{\kern0pt}gzJW}\ \isavar{gzv}{\isacharparenright}{\kern0pt}\ \isaconst{gzEmp}\ \isaconst{gzPair}\ \isaconst{gzUni}\ \isaconst{gzPow}\ \isaconst{gzSep}\ \isaconst{gzRep}\ \isaconst{gzCh}\ \isaconst{gzOmg}}%
}%
\SNIP{Hybrids-Paper-Statements:thm:gzJW-recs+2-0}{%
\isakeywordONE{thm}\isamarkupfalse%
\ gzJW{\isacharunderscore}{\kern0pt}recs%
\isanewline%
}%
\SNIP{Hybrids-Paper-Statements:thm:gzJW-recs+2-1}{%
\isa{\isaconst{gzf{\isacharunderscore}{\kern0pt}evalA}\ \isavar{mem}\ \isavar{memp}\ \isavar{mpair}\ \isavar{muni}\ \isavar{mpow}\ \isavar{mrep}\ \isavar{msep}\ \isavar{momg}\ \isavar{mch}\ \isavar{gzh}\ \isavar{gzv}\ {\isasymLongrightarrow}\ \isaconst{gsetW{\isacharunderscore}{\kern0pt}recs}\ \isaconst{gzS}\ \isaconst{gzEq}\ \isaconst{gzMem}\ \isaconst{gzAll}\ {\isacharparenleft}{\kern0pt}\isaconst{wftx}\ \isaconst{gzE}{\isacharparenright}{\kern0pt}\ {\isacharparenleft}{\kern0pt}\isaconst{hstepx}\ \isaconst{gzE}{\isacharparenright}{\kern0pt}\ {\isacharparenleft}{\kern0pt}\isaconst{gzf{\isacharunderscore}{\kern0pt}evalA{\isachardot}{\kern0pt}gzJW}\ \isavar{gzv}{\isacharparenright}{\kern0pt}}%
}%
\SNIP{Hybrids-Paper-Statements:thm:gz-All-F+2-0}{%
\isakeywordONE{thm}\isamarkupfalse%
\ gz{\isacharunderscore}{\kern0pt}All{\isacharunderscore}{\kern0pt}F%
\isanewline%
}%
\SNIP{Hybrids-Paper-Statements:thm:gz-All-F+2-1}{%
\isa{\isaconst{gzf{\isacharunderscore}{\kern0pt}evalA}\ \isavar{mem}\ \isavar{memp}\ \isavar{mpair}\ \isavar{muni}\ \isavar{mpow}\ \isavar{mrep}\ \isavar{msep}\ \isavar{momg}\ \isavar{mch}\ \isavar{gzh}\ \isavar{gzv}\ {\isasymLongrightarrow}\ \isavar{gzv}\ \isavar{{\isasymrho}}\ {\isacharparenleft}{\kern0pt}\isaconst{gzAll}\ \isavar{f}{\isacharparenright}{\kern0pt}\ {\isacharparenleft}{\kern0pt}\isaconst{VN}\ {\isasymlbrace}\isaconst{False}{\isasymrbrace}{\isacharparenright}{\kern0pt}\ {\isacharequal}{\kern0pt}\ {\isacharparenleft}{\kern0pt}{\isasymexists}\isabound{x}{\isachardot}{\kern0pt}\ \isavar{gzv}\ {\isacharparenleft}{\kern0pt}\isaconst{case{\isacharunderscore}{\kern0pt}nat}\ {\isacharparenleft}{\kern0pt}\isaconst{VS}\ \isabound{x}{\isacharparenright}{\kern0pt}\ \isavar{{\isasymrho}}{\isacharparenright}{\kern0pt}\ {\isacharparenleft}{\kern0pt}{\isacharparenleft}{\kern0pt}{\isasymupharpoonleft}\isavar{f}{\isacharparenright}{\kern0pt}\ \isactrlbold {\isasymcdot}\ \isactrlbold v\isactrlsub {\isadigit{0}}{\isacharparenright}{\kern0pt}\ {\isacharparenleft}{\kern0pt}\isaconst{VN}\ {\isasymlbrace}\isaconst{False}{\isasymrbrace}{\isacharparenright}{\kern0pt}{\isacharparenright}{\kern0pt}}%
}%
\SNIP{Hybrids-Paper-Statements:thm:gz-All-T+2-0}{%
\isakeywordONE{thm}\isamarkupfalse%
\ gz{\isacharunderscore}{\kern0pt}All{\isacharunderscore}{\kern0pt}T%
\isanewline%
}%
\SNIP{Hybrids-Paper-Statements:thm:gz-All-T+2-1}{%
\isa{\isaconst{gzf{\isacharunderscore}{\kern0pt}evalA}\ \isavar{mem}\ \isavar{memp}\ \isavar{mpair}\ \isavar{muni}\ \isavar{mpow}\ \isavar{mrep}\ \isavar{msep}\ \isavar{momg}\ \isavar{mch}\ \isavar{gzh}\ \isavar{gzv}\ {\isasymLongrightarrow}\ \isavar{gzv}\ \isavar{{\isasymrho}}\ {\isacharparenleft}{\kern0pt}\isaconst{gzAll}\ \isavar{f}{\isacharparenright}{\kern0pt}\ {\isacharparenleft}{\kern0pt}\isaconst{VN}\ {\isasymlbrace}\isaconst{True}{\isasymrbrace}{\isacharparenright}{\kern0pt}\ {\isacharequal}{\kern0pt}\ {\isacharparenleft}{\kern0pt}{\isasymforall}\isabound{x}{\isachardot}{\kern0pt}\ \isavar{gzv}\ {\isacharparenleft}{\kern0pt}\isaconst{case{\isacharunderscore}{\kern0pt}nat}\ {\isacharparenleft}{\kern0pt}\isaconst{VS}\ \isabound{x}{\isacharparenright}{\kern0pt}\ \isavar{{\isasymrho}}{\isacharparenright}{\kern0pt}\ {\isacharparenleft}{\kern0pt}{\isacharparenleft}{\kern0pt}{\isasymupharpoonleft}\isavar{f}{\isacharparenright}{\kern0pt}\ \isactrlbold {\isasymcdot}\ \isactrlbold v\isactrlsub {\isadigit{0}}{\isacharparenright}{\kern0pt}\ {\isacharparenleft}{\kern0pt}\isaconst{VN}\ {\isasymlbrace}\isaconst{True}{\isasymrbrace}{\isacharparenright}{\kern0pt}{\isacharparenright}{\kern0pt}}%
}%
\SNIP{Hybrids-Paper-Statements:thm:gz-Mem-TI+2-0}{%
\isakeywordONE{thm}\isamarkupfalse%
\ gz{\isacharunderscore}{\kern0pt}Mem{\isacharunderscore}{\kern0pt}TI%
\isanewline%
}%
\SNIP{Hybrids-Paper-Statements:thm:gz-Mem-TI+2-1}{%
\isa{{\isasymlbrakk}\isaconst{gzf{\isacharunderscore}{\kern0pt}evalA}\ \isavar{mem}\ \isavar{memp}\ \isavar{mpair}\ \isavar{muni}\ \isavar{mpow}\ \isavar{mrep}\ \isavar{msep}\ \isavar{momg}\ \isavar{mch}\ \isavar{gzh}\ \isavar{gzv}{\isacharsemicolon}{\kern0pt}\ \isavar{gzv}\ \isavar{{\isasymrho}}\ \isavar{a}\ {\isacharparenleft}{\kern0pt}\isaconst{VS}\ \isavar{x}{\isacharparenright}{\kern0pt}{\isacharsemicolon}{\kern0pt}\ \isavar{gzv}\ \isavar{{\isasymrho}}\ \isavar{b}\ {\isacharparenleft}{\kern0pt}\isaconst{VS}\ \isavar{y}{\isacharparenright}{\kern0pt}{\isacharsemicolon}{\kern0pt}\ \isavar{mem}\ \isavar{x}\ \isavar{y}{\isasymrbrakk}\ {\isasymLongrightarrow}\ \isavar{gzv}\ \isavar{{\isasymrho}}\ {\isacharparenleft}{\kern0pt}\isaconst{gzMem}\ \isavar{a}\ \isavar{b}{\isacharparenright}{\kern0pt}\ {\isacharparenleft}{\kern0pt}\isaconst{VN}\ {\isasymlbrace}\isaconst{True}{\isasymrbrace}{\isacharparenright}{\kern0pt}}%
}%
\SNIP{Hybrids-Paper-Statements:thm:gz-SL+2-0}{%
\isakeywordONE{thm}\isamarkupfalse%
\ gz{\isacharunderscore}{\kern0pt}SL%
\isanewline%
}%
\SNIP{Hybrids-Paper-Statements:thm:gz-SL+2-1}{%
\isa{{\isasymlbrakk}\isaconst{gzf{\isacharunderscore}{\kern0pt}evalA}\ \isavar{mem}\ \isavar{memp}\ \isavar{mpair}\ \isavar{muni}\ \isavar{mpow}\ \isavar{mrep}\ \isavar{msep}\ \isavar{momg}\ \isavar{mch}\ \isavar{gzh}\ \isavar{gzv}{\isacharsemicolon}{\kern0pt}\ \isaconst{gz{\isacharunderscore}{\kern0pt}fp{\isachardot}{\kern0pt}okV}\ \isavar{gzv}\ \isavar{{\isasymsigma}}\ \isavar{{\isasymrho}{\isadigit{0}}{\isachardot}{\kern0pt}{\isadigit{0}}}\ \isavar{{\isasymrho}}{\isasymrbrakk}\ {\isasymLongrightarrow}\ \isavar{gzv}\ \isavar{{\isasymrho}{\isadigit{0}}{\isachardot}{\kern0pt}{\isadigit{0}}}\ {\isacharparenleft}{\kern0pt}\isavar{{\isasymsigma}}\ {\isasymdownharpoonleft}\ \isavar{t}{\isacharparenright}{\kern0pt}\ \isavar{r}\ {\isacharequal}{\kern0pt}\ \isavar{gzv}\ \isavar{{\isasymrho}}\ \isavar{t}\ \isavar{r}}%
}%
\SNIP{Hybrids-Paper-Statements:thm:gz-app-vinst+2-0}{%
\isakeywordONE{thm}\isamarkupfalse%
\ gz{\isacharunderscore}{\kern0pt}app{\isacharunderscore}{\kern0pt}vinst%
\isanewline%
}%
\SNIP{Hybrids-Paper-Statements:thm:gz-app-vinst+2-1}{%
\isa{{\isasymlbrakk}\isaconst{gzf{\isacharunderscore}{\kern0pt}evalA}\ \isavar{mem}\ \isavar{memp}\ \isavar{mpair}\ \isavar{muni}\ \isavar{mpow}\ \isavar{mrep}\ \isavar{msep}\ \isavar{momg}\ \isavar{mch}\ \isavar{gzh}\ \isavar{gzv}{\isacharsemicolon}{\kern0pt}\ \isavar{gzv}\ \isavar{{\isasymrho}}\ \isavar{a}\ \isavar{c}{\isasymrbrakk}\ {\isasymLongrightarrow}\ \isavar{gzv}\ \isavar{{\isasymrho}}\ {\isacharparenleft}{\kern0pt}\isavar{f}\ \isactrlbold {\isasymcdot}\ \isavar{a}{\isacharparenright}{\kern0pt}\ \isavar{r}\ {\isacharequal}{\kern0pt}\ \isavar{gzv}\ {\isacharparenleft}{\kern0pt}\isaconst{case{\isacharunderscore}{\kern0pt}nat}\ \isavar{c}\ \isavar{{\isasymrho}}{\isacharparenright}{\kern0pt}\ {\isacharparenleft}{\kern0pt}{\isacharparenleft}{\kern0pt}{\isasymupharpoonleft}\isavar{f}{\isacharparenright}{\kern0pt}\ \isactrlbold {\isasymcdot}\ \isactrlbold v\isactrlsub {\isadigit{0}}{\isacharparenright}{\kern0pt}\ \isavar{r}}%
}%
\SNIP{Hybrids-Paper-Statements:thm:gz-dec-pred+2-0}{%
\isakeywordONE{thm}\isamarkupfalse%
\ gz{\isacharunderscore}{\kern0pt}dec{\isacharunderscore}{\kern0pt}pred%
\isanewline%
}%
\SNIP{Hybrids-Paper-Statements:thm:gz-dec-pred+2-1}{%
\isa{{\isasymlbrakk}\isaconst{gzf{\isacharunderscore}{\kern0pt}evalA}\ \isavar{mem}\ \isavar{memp}\ \isavar{mpair}\ \isavar{muni}\ \isavar{mpow}\ \isavar{mrep}\ \isavar{msep}\ \isavar{momg}\ \isavar{mch}\ \isavar{gzh}\ \isavar{gzv}{\isacharsemicolon}{\kern0pt}\ {\isasymexists}\isabound{b}{\isachardot}{\kern0pt}\ \isavar{gzv}\ \isavar{{\isasymrho}{\isacharprime}{\kern0pt}}\ \isavar{t}\ {\isacharparenleft}{\kern0pt}\isaconst{VN}\ {\isasymlbrace}\isabound{b}{\isasymrbrace}{\isacharparenright}{\kern0pt}{\isasymrbrakk}\ {\isasymLongrightarrow}\ \isavar{gzv}\ \isavar{{\isasymrho}{\isacharprime}{\kern0pt}}\ \isavar{t}\ {\isacharparenleft}{\kern0pt}\isaconst{VN}\ {\isasymlbrace}\isavar{gzv}\ \isavar{{\isasymrho}{\isacharprime}{\kern0pt}}\ \isavar{t}\ {\isacharparenleft}{\kern0pt}\isaconst{VN}\ {\isasymlbrace}\isaconst{True}{\isasymrbrace}{\isacharparenright}{\kern0pt}{\isasymrbrace}{\isacharparenright}{\kern0pt}}%
}%
\SNIP{Hybrids-Paper-Statements:thm:gz-sep-val+2-0}{%
\isakeywordONE{thm}\isamarkupfalse%
\ gz{\isacharunderscore}{\kern0pt}sep{\isacharunderscore}{\kern0pt}val%
\isanewline%
}%
\SNIP{Hybrids-Paper-Statements:thm:gz-sep-val+2-1}{%
\isa{{\isasymlbrakk}\isaconst{gzf{\isacharunderscore}{\kern0pt}evalA}\ \isavar{mem}\ \isavar{memp}\ \isavar{mpair}\ \isavar{muni}\ \isavar{mpow}\ \isavar{mrep}\ \isavar{msep}\ \isavar{momg}\ \isavar{mch}\ \isavar{gzh}\ \isavar{gzv}{\isacharsemicolon}{\kern0pt}\ \isavar{gzv}\ \isavar{{\isasymrho}}\ \isavar{a}\ {\isacharparenleft}{\kern0pt}\isaconst{VS}\ \isavar{A}{\isacharparenright}{\kern0pt}{\isacharsemicolon}{\kern0pt}\ \isavar{gzv}\ \isavar{{\isasymrho}}\ {\isacharparenleft}{\kern0pt}\isaconst{gset{\isacharunderscore}{\kern0pt}ops{\isachardot}{\kern0pt}sBall}\ \isaconst{gzMem}\ \isaconst{gzAll}\ \isavar{a}\ {\isacharparenleft}{\kern0pt}\isactrlbold {\isasymlambda}{\isacharparenleft}{\kern0pt}{\isacharparenleft}{\kern0pt}{\isasymupharpoonleft}\isavar{f}{\isacharparenright}{\kern0pt}\ \isactrlbold {\isasymcdot}\ \isactrlbold v\isactrlsub {\isadigit{0}}\ \isactrlbold B{\isacharparenright}{\kern0pt}{\isacharparenright}{\kern0pt}{\isacharparenright}{\kern0pt}\ {\isacharparenleft}{\kern0pt}\isaconst{VN}\ {\isasymlbrace}\isaconst{True}{\isasymrbrace}{\isacharparenright}{\kern0pt}{\isasymrbrakk}\ {\isasymLongrightarrow}\ \isavar{gzv}\ \isavar{{\isasymrho}}\ {\isacharparenleft}{\kern0pt}\isaconst{gzSep}\ \isavar{a}\ \isavar{f}{\isacharparenright}{\kern0pt}\ {\isacharparenleft}{\kern0pt}\isaconst{VS}\ {\isacharparenleft}{\kern0pt}\isavar{msep}\ \isavar{A}\ {\isacharparenleft}{\kern0pt}\isaconst{gzf{\isacharunderscore}{\kern0pt}evalA{\isachardot}{\kern0pt}gzSepP}\ \isavar{mem}\ \isavar{gzv}\ \isavar{{\isasymrho}}\ \isavar{A}\ \isavar{f}{\isacharparenright}{\kern0pt}{\isacharparenright}{\kern0pt}{\isacharparenright}{\kern0pt}}%
}%
\SNIP{Hybrids-Paper-Statements:thm:gz-sig-model+2-0}{%
\isakeywordONE{thm}\isamarkupfalse%
\ gz{\isacharunderscore}{\kern0pt}sig{\isacharunderscore}{\kern0pt}model%
\isanewline%
}%
\SNIP{Hybrids-Paper-Statements:thm:gz-sig-model+2-1}{%
\isa{\isaconst{gzf{\isacharunderscore}{\kern0pt}evalA}\ \isavar{mem}\ \isavar{memp}\ \isavar{mpair}\ \isavar{muni}\ \isavar{mpow}\ \isavar{mrep}\ \isavar{msep}\ \isavar{momg}\ \isavar{mch}\ \isavar{gzh}\ \isavar{gzv}\ {\isasymLongrightarrow}\ \isaconst{sig{\isacharunderscore}{\kern0pt}model}\ {\isacharparenleft}{\kern0pt}\isaconst{wftx}\ \isaconst{gzE}{\isacharparenright}{\kern0pt}\ {\isacharparenleft}{\kern0pt}\isaconst{hstepx}\ \isaconst{gzE}{\isacharparenright}{\kern0pt}\ {\isacharparenleft}{\kern0pt}\isaconst{gzf{\isacharunderscore}{\kern0pt}evalA{\isachardot}{\kern0pt}gzM}\ \isavar{gzv}{\isacharparenright}{\kern0pt}}%
}%
\SNIP{Hybrids-Paper-Statements:thm:gz-wmodel-core-of+2-0}{%
\isakeywordONE{thm}\isamarkupfalse%
\ gz{\isacharunderscore}{\kern0pt}wmodel{\isacharunderscore}{\kern0pt}core{\isacharunderscore}{\kern0pt}of%
\isanewline%
}%
\SNIP{Hybrids-Paper-Statements:thm:gz-wmodel-core-of+2-1}{%
\isa{{\isasymlbrakk}\isaconst{gzf{\isacharunderscore}{\kern0pt}evalA}\ \isavar{mem}\ \isavar{memp}\ \isavar{mpair}\ \isavar{muni}\ \isavar{mpow}\ \isavar{mrep}\ \isavar{msep}\ \isavar{momg}\ \isavar{mch}\ \isavar{gzh}\ \isavar{gzv}{\isacharsemicolon}{\kern0pt}\ \isaconst{zf{\isacharunderscore}{\kern0pt}model{\isacharunderscore}{\kern0pt}core}\ \isavar{mem}\ \isavar{memp}\ \isavar{mpair}\ \isavar{muni}\ \isavar{mpow}\ \isavar{mrep}\ \isavar{msep}\ \isavar{mch}{\isasymrbrakk}\ {\isasymLongrightarrow}\ \isaconst{gz{\isacharunderscore}{\kern0pt}fpmodel{\isacharunderscore}{\kern0pt}core}\ \isavar{mem}\ \isavar{memp}\ \isavar{mpair}\ \isavar{muni}\ \isavar{mpow}\ \isavar{mrep}\ \isavar{msep}\ \isavar{momg}\ \isavar{mch}\ \isavar{gzh}\ \isavar{gzv}}%
}%
\SNIP{Hybrids-Paper-Statements:thm:gz-wmodel-parts+2-0}{%
\isakeywordONE{thm}\isamarkupfalse%
\ gz{\isacharunderscore}{\kern0pt}wmodel{\isacharunderscore}{\kern0pt}parts%
\isanewline%
}%
\SNIP{Hybrids-Paper-Statements:thm:gz-wmodel-parts+2-1}{%
\isa{{\isasymlbrakk}\isaconst{gzf{\isacharunderscore}{\kern0pt}evalA}\ \isavar{mem}\ \isavar{memp}\ \isavar{mpair}\ \isavar{muni}\ \isavar{mpow}\ \isavar{mrep}\ \isavar{msep}\ \isavar{momg}\ \isavar{mch}\ \isavar{gzh}\ \isavar{gzv}{\isacharsemicolon}{\kern0pt}\ \isaconst{gz{\isacharunderscore}{\kern0pt}fpmodel}\ \isavar{mem}\ \isavar{memp}\ \isavar{mpair}\ \isavar{muni}\ \isavar{mpow}\ \isavar{mrep}\ \isavar{msep}\ \isavar{momg}\ \isavar{mch}\ \isavar{gzh}\ \isavar{gzv}{\isasymrbrakk}\ {\isasymLongrightarrow}\ \isaconst{gz{\isacharunderscore}{\kern0pt}fpmodel{\isacharunderscore}{\kern0pt}core}\ \isavar{mem}\ \isavar{memp}\ \isavar{mpair}\ \isavar{muni}\ \isavar{mpow}\ \isavar{mrep}\ \isavar{msep}\ \isavar{momg}\ \isavar{mch}\ \isavar{gzh}\ \isavar{gzv}\isasep\isanewline%
}%
\SNIP{Hybrids-Paper-Statements:thm:gz-wmodel-parts+2-2}{%
{\isasymlbrakk}\isaconst{gzf{\isacharunderscore}{\kern0pt}evalA}\ \isavar{mem}\ \isavar{memp}\ \isavar{mpair}\ \isavar{muni}\ \isavar{mpow}\ \isavar{mrep}\ \isavar{msep}\ \isavar{momg}\ \isavar{mch}\ \isavar{gzh}\ \isavar{gzv}{\isacharsemicolon}{\kern0pt}\ \isaconst{gz{\isacharunderscore}{\kern0pt}fpmodel}\ \isavar{mem}\ \isavar{memp}\ \isavar{mpair}\ \isavar{muni}\ \isavar{mpow}\ \isavar{mrep}\ \isavar{msep}\ \isavar{momg}\ \isavar{mch}\ \isavar{gzh}\ \isavar{gzv}{\isasymrbrakk}\ {\isasymLongrightarrow}\ \isaconst{zm{\isacharunderscore}{\kern0pt}inf}\ \isavar{mem}\ \isavar{memp}\ \isavar{mpair}\ \isavar{muni}\ \isavar{momg}}%
}%
\SNIP{Hybrids-Paper-Statements:thm:gzf-ent-gzJW-fin+2-0}{%
\isakeywordONE{thm}\isamarkupfalse%
\ gzf{\isacharunderscore}{\kern0pt}ent{\isacharunderscore}{\kern0pt}gzJW{\isacharunderscore}{\kern0pt}fin%
\isanewline%
}%
\SNIP{Hybrids-Paper-Statements:thm:gzf-ent-gzJW-fin+2-1}{%
\isa{{\isasymlbrakk}\isaconst{gzf{\isacharunderscore}{\kern0pt}evalA}\ \isavar{mem}\ \isavar{memp}\ \isavar{mpair}\ \isavar{muni}\ \isavar{mpow}\ \isavar{mrep}\ \isavar{msep}\ \isavar{momg}\ \isavar{mch}\ \isavar{gzh}\ \isavar{gzv}{\isacharsemicolon}{\kern0pt}\ \isaconst{zf{\isacharunderscore}{\kern0pt}model{\isacharunderscore}{\kern0pt}core}\ \isavar{mem}\ \isavar{memp}\ \isavar{mpair}\ \isavar{muni}\ \isavar{mpow}\ \isavar{mrep}\ \isavar{msep}\ \isavar{mch}{\isacharsemicolon}{\kern0pt}\ \isaconst{PInf}\ {\isasymnotin}\ \isavar{gp}{\isacharsemicolon}{\kern0pt}\ \isaconst{gzf{\isacharunderscore}{\kern0pt}ent}\ \isavar{gp}\ \isavar{{\isasymGamma}}\ \isavar{c}{\isasymrbrakk}\ {\isasymLongrightarrow}\ \isaconst{gzf{\isacharunderscore}{\kern0pt}evalA{\isachardot}{\kern0pt}gzJW}\ \isavar{gzv}\ \isavar{{\isasymGamma}}\ \isavar{c}}%
}%
\SNIP{Hybrids-Paper-Statements:thm:gzf-ent-gzJW-fin-w+2-0}{%
\isakeywordONE{thm}\isamarkupfalse%
\ gzf{\isacharunderscore}{\kern0pt}ent{\isacharunderscore}{\kern0pt}gzJW{\isacharunderscore}{\kern0pt}fin{\isacharunderscore}{\kern0pt}w%
\isanewline%
}%
\SNIP{Hybrids-Paper-Statements:thm:gzf-ent-gzJW-fin-w+2-1}{%
\isa{{\isasymlbrakk}\isaconst{gzf{\isacharunderscore}{\kern0pt}evalA}\ \isavar{mem}\ \isavar{memp}\ \isavar{mpair}\ \isavar{muni}\ \isavar{mpow}\ \isavar{mrep}\ \isavar{msep}\ \isavar{momg}\ \isavar{mch}\ \isavar{gzh}\ \isavar{gzv}{\isacharsemicolon}{\kern0pt}\ \isaconst{gz{\isacharunderscore}{\kern0pt}fpmodel{\isacharunderscore}{\kern0pt}core}\ \isavar{mem}\ \isavar{memp}\ \isavar{mpair}\ \isavar{muni}\ \isavar{mpow}\ \isavar{mrep}\ \isavar{msep}\ \isavar{momg}\ \isavar{mch}\ \isavar{gzh}\ \isavar{gzv}{\isacharsemicolon}{\kern0pt}\ \isaconst{PInf}\ {\isasymnotin}\ \isavar{gp}{\isacharsemicolon}{\kern0pt}\ \isaconst{gzf{\isacharunderscore}{\kern0pt}ent}\ \isavar{gp}\ \isavar{{\isasymGamma}}\ \isavar{c}{\isasymrbrakk}\ {\isasymLongrightarrow}\ \isaconst{gzf{\isacharunderscore}{\kern0pt}evalA{\isachardot}{\kern0pt}gzJW}\ \isavar{gzv}\ \isavar{{\isasymGamma}}\ \isavar{c}}%
}%
\SNIP{Hybrids-Paper-Statements:thm:gzf-ent-gzJW-w+2-0}{%
\isakeywordONE{thm}\isamarkupfalse%
\ gzf{\isacharunderscore}{\kern0pt}ent{\isacharunderscore}{\kern0pt}gzJW{\isacharunderscore}{\kern0pt}w%
\isanewline%
}%
\SNIP{Hybrids-Paper-Statements:thm:gzf-ent-gzJW-w+2-1}{%
\isa{{\isasymlbrakk}\isaconst{gzf{\isacharunderscore}{\kern0pt}evalA}\ \isavar{mem}\ \isavar{memp}\ \isavar{mpair}\ \isavar{muni}\ \isavar{mpow}\ \isavar{mrep}\ \isavar{msep}\ \isavar{momg}\ \isavar{mch}\ \isavar{gzh}\ \isavar{gzv}{\isacharsemicolon}{\kern0pt}\ \isaconst{gz{\isacharunderscore}{\kern0pt}fpmodel}\ \isavar{mem}\ \isavar{memp}\ \isavar{mpair}\ \isavar{muni}\ \isavar{mpow}\ \isavar{mrep}\ \isavar{msep}\ \isavar{momg}\ \isavar{mch}\ \isavar{gzh}\ \isavar{gzv}{\isacharsemicolon}{\kern0pt}\ \isaconst{gzf{\isacharunderscore}{\kern0pt}ent}\ \isavar{gp}\ \isavar{{\isasymGamma}}\ \isavar{c}{\isasymrbrakk}\ {\isasymLongrightarrow}\ \isaconst{gzf{\isacharunderscore}{\kern0pt}evalA{\isachardot}{\kern0pt}gzJW}\ \isavar{gzv}\ \isavar{{\isasymGamma}}\ \isavar{c}}%
}%
\SNIP{Hybrids-Paper-Statements:thm:gzf-sound-fin+2-0}{%
\isakeywordONE{thm}\isamarkupfalse%
\ gzf{\isacharunderscore}{\kern0pt}sound{\isacharunderscore}{\kern0pt}fin%
\isanewline%
}%
\SNIP{Hybrids-Paper-Statements:thm:gzf-sound-fin+2-1}{%
\isa{{\isasymlbrakk}\isaconst{gzf{\isacharunderscore}{\kern0pt}evalA}\ \isavar{mem}\ \isavar{memp}\ \isavar{mpair}\ \isavar{muni}\ \isavar{mpow}\ \isavar{mrep}\ \isavar{msep}\ \isavar{momg}\ \isavar{mch}\ \isavar{gzh}\ \isavar{gzv}{\isacharsemicolon}{\kern0pt}\ \isaconst{zf{\isacharunderscore}{\kern0pt}model{\isacharunderscore}{\kern0pt}core}\ \isavar{mem}\ \isavar{memp}\ \isavar{mpair}\ \isavar{muni}\ \isavar{mpow}\ \isavar{mrep}\ \isavar{msep}\ \isavar{mch}{\isacharsemicolon}{\kern0pt}\ \isaconst{PInf}\ {\isasymnotin}\ \isavar{gp}{\isasymrbrakk}\ {\isasymLongrightarrow}\ {\isasymnot}\ \isaconst{gzf{\isacharunderscore}{\kern0pt}ent}\ \isavar{gp}\ {\isacharbraceleft}{\kern0pt}{\isacharbar}{\kern0pt}{\isacharbar}{\kern0pt}{\isacharbraceright}{\kern0pt}\ {\isacharparenleft}{\kern0pt}\isactrlbold {\isadigit{0}}\ \isactrlbold {\isacharequal}{\kern0pt}\ \isactrlbold {\isadigit{1}}{\isacharparenright}{\kern0pt}}%
}%
\SNIP{Hybrids-Paper-Statements:thm:gzf-sound-w+2-0}{%
\isakeywordONE{thm}\isamarkupfalse%
\ gzf{\isacharunderscore}{\kern0pt}sound{\isacharunderscore}{\kern0pt}w%
\isanewline%
}%
\SNIP{Hybrids-Paper-Statements:thm:gzf-sound-w+2-1}{%
\isa{{\isasymlbrakk}\isaconst{gzf{\isacharunderscore}{\kern0pt}evalA}\ \isavar{mem}\ \isavar{memp}\ \isavar{mpair}\ \isavar{muni}\ \isavar{mpow}\ \isavar{mrep}\ \isavar{msep}\ \isavar{momg}\ \isavar{mch}\ \isavar{gzh}\ \isavar{gzv}{\isacharsemicolon}{\kern0pt}\ \isaconst{gz{\isacharunderscore}{\kern0pt}fpmodel}\ \isavar{mem}\ \isavar{memp}\ \isavar{mpair}\ \isavar{muni}\ \isavar{mpow}\ \isavar{mrep}\ \isavar{msep}\ \isavar{momg}\ \isavar{mch}\ \isavar{gzh}\ \isavar{gzv}{\isasymrbrakk}\ {\isasymLongrightarrow}\ {\isasymnot}\ \isaconst{gzf{\isacharunderscore}{\kern0pt}ent}\ \isavar{gp}\ {\isacharbraceleft}{\kern0pt}{\isacharbar}{\kern0pt}{\isacharbar}{\kern0pt}{\isacharbraceright}{\kern0pt}\ {\isacharparenleft}{\kern0pt}\isactrlbold {\isadigit{0}}\ \isactrlbold {\isacharequal}{\kern0pt}\ \isactrlbold {\isadigit{1}}{\isacharparenright}{\kern0pt}}%
}%
\SNIP{Hybrids-Paper-Statements:thm:gzw-ch-of+2-0}{%
\isakeywordONE{thm}\isamarkupfalse%
\ gzw{\isacharunderscore}{\kern0pt}ch{\isacharunderscore}{\kern0pt}of%
\isanewline%
}%
\SNIP{Hybrids-Paper-Statements:thm:gzw-ch-of+2-1}{%
\isa{{\isasymlbrakk}\isaconst{gzf{\isacharunderscore}{\kern0pt}evalA}\ \isavar{mem}\ \isavar{memp}\ \isavar{mpair}\ \isavar{muni}\ \isavar{mpow}\ \isavar{mrep}\ \isavar{msep}\ \isavar{momg}\ \isavar{mch}\ \isavar{gzh}\ \isavar{gzv}{\isacharsemicolon}{\kern0pt}\ \isaconst{zm{\isacharunderscore}{\kern0pt}choice}\ \isavar{mch}{\isasymrbrakk}\ {\isasymLongrightarrow}\ \isaconst{gzw{\isacharunderscore}{\kern0pt}chA}\ \isavar{mem}\ \isavar{memp}\ \isavar{mpair}\ \isavar{muni}\ \isavar{mpow}\ \isavar{mrep}\ \isavar{msep}\ \isavar{momg}\ \isavar{mch}\ \isavar{gzh}\ \isavar{gzv}}%
}%
\SNIP{Hybrids-Paper-Statements:thm:gzw-found-dec-of+2-0}{%
\isakeywordONE{thm}\isamarkupfalse%
\ gzw{\isacharunderscore}{\kern0pt}found{\isacharunderscore}{\kern0pt}dec{\isacharunderscore}{\kern0pt}of%
\isanewline%
}%
\SNIP{Hybrids-Paper-Statements:thm:gzw-found-dec-of+2-1}{%
\isa{{\isasymlbrakk}\isaconst{gzf{\isacharunderscore}{\kern0pt}evalA}\ \isavar{mem}\ \isavar{memp}\ \isavar{mpair}\ \isavar{muni}\ \isavar{mpow}\ \isavar{mrep}\ \isavar{msep}\ \isavar{momg}\ \isavar{mch}\ \isavar{gzh}\ \isavar{gzv}{\isacharsemicolon}{\kern0pt}\ \isaconst{zm{\isacharunderscore}{\kern0pt}base}\ \isavar{mem}{\isasymrbrakk}\ {\isasymLongrightarrow}\ \isaconst{gzw{\isacharunderscore}{\kern0pt}found{\isacharunderscore}{\kern0pt}decA}\ \isavar{mem}\ \isavar{memp}\ \isavar{mpair}\ \isavar{muni}\ \isavar{mpow}\ \isavar{mrep}\ \isavar{msep}\ \isavar{momg}\ \isavar{mch}\ \isavar{gzh}\ \isavar{gzv}}%
}%
\SNIP{Hybrids-Paper-Statements:thm:gzw-found-of+2-0}{%
\isakeywordONE{thm}\isamarkupfalse%
\ gzw{\isacharunderscore}{\kern0pt}found{\isacharunderscore}{\kern0pt}of%
\isanewline%
}%
\SNIP{Hybrids-Paper-Statements:thm:gzw-found-of+2-1}{%
\isa{{\isasymlbrakk}\isaconst{gzf{\isacharunderscore}{\kern0pt}evalA}\ \isavar{mem}\ \isavar{memp}\ \isavar{mpair}\ \isavar{muni}\ \isavar{mpow}\ \isavar{mrep}\ \isavar{msep}\ \isavar{momg}\ \isavar{mch}\ \isavar{gzh}\ \isavar{gzv}{\isacharsemicolon}{\kern0pt}\ \isaconst{zm{\isacharunderscore}{\kern0pt}base}\ \isavar{mem}{\isasymrbrakk}\ {\isasymLongrightarrow}\ \isaconst{gzw{\isacharunderscore}{\kern0pt}foundA}\ \isavar{mem}\ \isavar{memp}\ \isavar{mpair}\ \isavar{muni}\ \isavar{mpow}\ \isavar{mrep}\ \isavar{msep}\ \isavar{momg}\ \isavar{mch}\ \isavar{gzh}\ \isavar{gzv}}%
}%
\SNIP{Hybrids-Paper-Statements:thm:gzw-rep-of+2-0}{%
\isakeywordONE{thm}\isamarkupfalse%
\ gzw{\isacharunderscore}{\kern0pt}rep{\isacharunderscore}{\kern0pt}of%
\isanewline%
}%
\SNIP{Hybrids-Paper-Statements:thm:gzw-rep-of+2-1}{%
\isa{{\isasymlbrakk}\isaconst{gzf{\isacharunderscore}{\kern0pt}evalA}\ \isavar{mem}\ \isavar{memp}\ \isavar{mpair}\ \isavar{muni}\ \isavar{mpow}\ \isavar{mrep}\ \isavar{msep}\ \isavar{momg}\ \isavar{mch}\ \isavar{gzh}\ \isavar{gzv}{\isacharsemicolon}{\kern0pt}\ \isaconst{zm{\isacharunderscore}{\kern0pt}rep}\ \isavar{mem}\ \isavar{mrep}{\isasymrbrakk}\ {\isasymLongrightarrow}\ \isaconst{gzw{\isacharunderscore}{\kern0pt}repA}\ \isavar{mem}\ \isavar{memp}\ \isavar{mpair}\ \isavar{muni}\ \isavar{mpow}\ \isavar{mrep}\ \isavar{msep}\ \isavar{momg}\ \isavar{mch}\ \isavar{gzh}\ \isavar{gzv}}%
}%
\SNIP{Hybrids-Paper-Statements:thm:gzw-sep-of+2-0}{%
\isakeywordONE{thm}\isamarkupfalse%
\ gzw{\isacharunderscore}{\kern0pt}sep{\isacharunderscore}{\kern0pt}of%
\isanewline%
}%
\SNIP{Hybrids-Paper-Statements:thm:gzw-sep-of+2-1}{%
\isa{{\isasymlbrakk}\isaconst{gzf{\isacharunderscore}{\kern0pt}evalA}\ \isavar{mem}\ \isavar{memp}\ \isavar{mpair}\ \isavar{muni}\ \isavar{mpow}\ \isavar{mrep}\ \isavar{msep}\ \isavar{momg}\ \isavar{mch}\ \isavar{gzh}\ \isavar{gzv}{\isacharsemicolon}{\kern0pt}\ \isaconst{zm{\isacharunderscore}{\kern0pt}sep}\ \isavar{mem}\ \isavar{msep}{\isasymrbrakk}\ {\isasymLongrightarrow}\ \isaconst{gzw{\isacharunderscore}{\kern0pt}sepA}\ \isavar{mem}\ \isavar{memp}\ \isavar{mpair}\ \isavar{muni}\ \isavar{mpow}\ \isavar{mrep}\ \isavar{msep}\ \isavar{momg}\ \isavar{mch}\ \isavar{gzh}\ \isavar{gzv}}%
}%
\SNIP{Hybrids-Paper-Statements:context:gml-rules+1-0}{%
\isakeywordONE{context}\isamarkupfalse%
\ gml{\isacharunderscore}{\kern0pt}rules%
}%
\SNIP{Hybrids-Paper-Statements:thm:gml-sound+1-0}{%
\isakeywordONE{thm}\isamarkupfalse%
\ gml{\isacharunderscore}{\kern0pt}sound%
\isanewline%
}%
\SNIP{Hybrids-Paper-Statements:thm:gml-sound+1-1}{%
\isa{{\isasymlbrakk}\isaconst{gml{\isacharunderscore}{\kern0pt}rules}\ \isavar{Ty}\ \isavar{TyEq}\ \isavar{El}\ \isavar{ElEq}\ \isavar{Mor}{\isacharsemicolon}{\kern0pt}\ \isaconst{gml{\isacharunderscore}{\kern0pt}derF}\ \isavar{n}\ \isavar{J}{\isasymrbrakk}\ {\isasymLongrightarrow}\ \isaconst{gml{\isacharunderscore}{\kern0pt}rules{\isacharunderscore}{\kern0pt}fin{\isachardot}{\kern0pt}gml{\isacharunderscore}{\kern0pt}holds}\ \isavar{Ty}\ \isavar{TyEq}\ \isavar{El}\ \isavar{ElEq}\ \isavar{Mor}\ \isavar{J}}%
}%
\SNIP{Hybrids-Paper-Statements:context:gml-jfin+1-0}{%
\isakeywordONE{context}\isamarkupfalse%
\ gml{\isacharunderscore}{\kern0pt}jfin%
}%
\SNIP{Hybrids-Paper-Statements:thm:gml-s-fin-rules+1-0}{%
\isakeywordONE{thm}\isamarkupfalse%
\ gml{\isacharunderscore}{\kern0pt}s{\isacharunderscore}{\kern0pt}fin{\isacharunderscore}{\kern0pt}rules%
\isanewline%
}%
\SNIP{Hybrids-Paper-Statements:thm:gml-s-fin-rules+1-1}{%
\isa{\isaconst{gml{\isacharunderscore}{\kern0pt}jfin}\ \isavar{sS}\ \isavar{sEq}\ \isavar{sMem}\ \isavar{sAll}\ \isavar{W}\ \isavar{HS}\ \isavar{ent}\ \isavar{cT}\ \isavar{cO}\ \isavar{jsT}\ \isavar{jsO}\ \isavar{jV}\ \isavar{jlT}\ \isavar{jlO}\ \isavar{jiT}\ \isavar{jiO}\ \isavar{ji{\isadigit{2}}O}\ \isavar{gU}\ \isavar{gFin}\ \isavar{gFinEl}\ \isavar{gFinRec}\ \isavar{jFin}\ \isavar{jFinEl}\ \isavar{jFinRec}\ {\isasymLongrightarrow}\ \isaconst{gml{\isacharunderscore}{\kern0pt}jsig{\isachardot}{\kern0pt}gml{\isacharunderscore}{\kern0pt}Ty}\ \isavar{sS}\ \isavar{sMem}\ \isavar{W}\ \isavar{ent}\ \isavar{cT}\ \isavar{gU}\ \isavar{gBase}\ \isavar{{\isasymGamma}}\ {\isacharparenleft}{\kern0pt}\isavar{jFin}\ \isavar{k}{\isacharparenright}{\kern0pt}\isasep\isanewline%
}%
\SNIP{Hybrids-Paper-Statements:thm:gml-s-fin-rules+1-2}{%
{\isasymlbrakk}\isaconst{gml{\isacharunderscore}{\kern0pt}jfin}\ \isavar{sS}\ \isavar{sEq}\ \isavar{sMem}\ \isavar{sAll}\ \isavar{W}\ \isavar{HS}\ \isavar{ent}\ \isavar{cT}\ \isavar{cO}\ \isavar{jsT}\ \isavar{jsO}\ \isavar{jV}\ \isavar{jlT}\ \isavar{jlO}\ \isavar{jiT}\ \isavar{jiO}\ \isavar{ji{\isadigit{2}}O}\ \isavar{gU}\ \isavar{gFin}\ \isavar{gFinEl}\ \isavar{gFinRec}\ \isavar{jFin}\ \isavar{jFinEl}\ \isavar{jFinRec}{\isacharsemicolon}{\kern0pt}\ \isavar{m}\ {\isacharless}{\kern0pt}\ \isavar{k}{\isasymrbrakk}\ {\isasymLongrightarrow}\ \isaconst{gml{\isacharunderscore}{\kern0pt}jsig{\isachardot}{\kern0pt}gml{\isacharunderscore}{\kern0pt}El}\ \isavar{sS}\ \isavar{sMem}\ \isavar{W}\ \isavar{ent}\ \isavar{cT}\ \isavar{cO}\ \isavar{gU}\ \isavar{gBase}\ \isavar{{\isasymGamma}}\ {\isacharparenleft}{\kern0pt}\isavar{jFinEl}\ \isavar{k}\ \isavar{m}{\isacharparenright}{\kern0pt}\ {\isacharparenleft}{\kern0pt}\isavar{jFin}\ \isavar{k}{\isacharparenright}{\kern0pt}\isasep\isanewline%
}%
\SNIP{Hybrids-Paper-Statements:thm:gml-s-fin-rules+1-3}{%
{\isasymlbrakk}\isaconst{gml{\isacharunderscore}{\kern0pt}jfin}\ \isavar{sS}\ \isavar{sEq}\ \isavar{sMem}\ \isavar{sAll}\ \isavar{W}\ \isavar{HS}\ \isavar{ent}\ \isavar{cT}\ \isavar{cO}\ \isavar{jsT}\ \isavar{jsO}\ \isavar{jV}\ \isavar{jlT}\ \isavar{jlO}\ \isavar{jiT}\ \isavar{jiO}\ \isavar{ji{\isadigit{2}}O}\ \isavar{gU}\ \isavar{gFin}\ \isavar{gFinEl}\ \isavar{gFinRec}\ \isavar{jFin}\ \isavar{jFinEl}\ \isavar{jFinRec}{\isacharsemicolon}{\kern0pt}\ \isaconst{gml{\isacharunderscore}{\kern0pt}jsig{\isachardot}{\kern0pt}gml{\isacharunderscore}{\kern0pt}Ty}\ \isavar{sS}\ \isavar{sMem}\ \isavar{W}\ \isavar{ent}\ \isavar{cT}\ \isavar{gU}\ \isavar{gBase}\ {\isacharparenleft}{\kern0pt}\isavar{jFin}\ \isavar{k}\ {\isacharhash}{\kern0pt}\ \isavar{{\isasymGamma}}{\isacharparenright}{\kern0pt}\ \isavar{C}{\isacharsemicolon}{\kern0pt}\ \isaconst{length}\ \isavar{cs}\ {\isacharequal}{\kern0pt}\ \isavar{k}{\isacharsemicolon}{\kern0pt}\ {\isasymAnd}\isabound{m}{\isachardot}{\kern0pt}\ \isabound{m}\ {\isacharless}{\kern0pt}\ \isavar{k}\ {\isasymLongrightarrow}\ \isaconst{gml{\isacharunderscore}{\kern0pt}jsig{\isachardot}{\kern0pt}gml{\isacharunderscore}{\kern0pt}El}\ \isavar{sS}\ \isavar{sMem}\ \isavar{W}\ \isavar{ent}\ \isavar{cT}\ \isavar{cO}\ \isavar{gU}\ \isavar{gBase}\ \isavar{{\isasymGamma}}\ {\isacharparenleft}{\kern0pt}\isavar{cs}\ {\isacharbang}{\kern0pt}\ \isabound{m}{\isacharparenright}{\kern0pt}\ {\isacharparenleft}{\kern0pt}\isavar{jiT}\ {\isacharparenleft}{\kern0pt}\isavar{jFinEl}\ \isavar{k}\ \isabound{m}{\isacharparenright}{\kern0pt}\ \isavar{C}{\isacharparenright}{\kern0pt}{\isacharsemicolon}{\kern0pt}\ \isaconst{gml{\isacharunderscore}{\kern0pt}jsig{\isachardot}{\kern0pt}gml{\isacharunderscore}{\kern0pt}El}\ \isavar{sS}\ \isavar{sMem}\ \isavar{W}\ \isavar{ent}\ \isavar{cT}\ \isavar{cO}\ \isavar{gU}\ \isavar{gBase}\ \isavar{{\isasymGamma}}\ \isavar{c}\ {\isacharparenleft}{\kern0pt}\isavar{jFin}\ \isavar{k}{\isacharparenright}{\kern0pt}{\isasymrbrakk}\ {\isasymLongrightarrow}\ \isaconst{gml{\isacharunderscore}{\kern0pt}jsig{\isachardot}{\kern0pt}gml{\isacharunderscore}{\kern0pt}El}\ \isavar{sS}\ \isavar{sMem}\ \isavar{W}\ \isavar{ent}\ \isavar{cT}\ \isavar{cO}\ \isavar{gU}\ \isavar{gBase}\ \isavar{{\isasymGamma}}\ {\isacharparenleft}{\kern0pt}\isavar{jFinRec}\ \isavar{k}\ \isavar{C}\ \isavar{cs}\ \isavar{c}{\isacharparenright}{\kern0pt}\ {\isacharparenleft}{\kern0pt}\isavar{jiT}\ \isavar{c}\ \isavar{C}{\isacharparenright}{\kern0pt}\isasep\isanewline%
}%
\SNIP{Hybrids-Paper-Statements:thm:gml-s-fin-rules+1-4}{%
{\isasymlbrakk}\isaconst{gml{\isacharunderscore}{\kern0pt}jfin}\ \isavar{sS}\ \isavar{sEq}\ \isavar{sMem}\ \isavar{sAll}\ \isavar{W}\ \isavar{HS}\ \isavar{ent}\ \isavar{cT}\ \isavar{cO}\ \isavar{jsT}\ \isavar{jsO}\ \isavar{jV}\ \isavar{jlT}\ \isavar{jlO}\ \isavar{jiT}\ \isavar{jiO}\ \isavar{ji{\isadigit{2}}O}\ \isavar{gU}\ \isavar{gFin}\ \isavar{gFinEl}\ \isavar{gFinRec}\ \isavar{jFin}\ \isavar{jFinEl}\ \isavar{jFinRec}{\isacharsemicolon}{\kern0pt}\ \isaconst{gml{\isacharunderscore}{\kern0pt}jsig{\isachardot}{\kern0pt}gml{\isacharunderscore}{\kern0pt}Ty}\ \isavar{sS}\ \isavar{sMem}\ \isavar{W}\ \isavar{ent}\ \isavar{cT}\ \isavar{gU}\ \isavar{gBase}\ {\isacharparenleft}{\kern0pt}\isavar{jFin}\ \isavar{k}\ {\isacharhash}{\kern0pt}\ \isavar{{\isasymGamma}}{\isacharparenright}{\kern0pt}\ \isavar{C}{\isacharsemicolon}{\kern0pt}\ \isaconst{gml{\isacharunderscore}{\kern0pt}jsig{\isachardot}{\kern0pt}gml{\isacharunderscore}{\kern0pt}TyEq}\ \isavar{sS}\ \isavar{sEq}\ \isavar{sMem}\ \isavar{W}\ \isavar{ent}\ \isavar{cT}\ \isavar{gU}\ \isavar{gBase}\ {\isacharparenleft}{\kern0pt}\isavar{jFin}\ \isavar{k}\ {\isacharhash}{\kern0pt}\ \isavar{{\isasymGamma}}{\isacharparenright}{\kern0pt}\ \isavar{C}\ \isavar{C{\isacharprime}{\kern0pt}}{\isacharsemicolon}{\kern0pt}\ \isaconst{length}\ \isavar{cs}\ {\isacharequal}{\kern0pt}\ \isavar{k}{\isacharsemicolon}{\kern0pt}\ \isaconst{length}\ \isavar{cs{\isacharprime}{\kern0pt}}\ {\isacharequal}{\kern0pt}\ \isavar{k}{\isacharsemicolon}{\kern0pt}\ {\isasymAnd}\isabound{m}{\isachardot}{\kern0pt}\ \isabound{m}\ {\isacharless}{\kern0pt}\ \isavar{k}\ {\isasymLongrightarrow}\ \isaconst{gml{\isacharunderscore}{\kern0pt}jsig{\isachardot}{\kern0pt}gml{\isacharunderscore}{\kern0pt}ElEq}\ \isavar{sS}\ \isavar{sEq}\ \isavar{sMem}\ \isavar{W}\ \isavar{ent}\ \isavar{cT}\ \isavar{cO}\ \isavar{gU}\ \isavar{gBase}\ \isavar{{\isasymGamma}}\ {\isacharparenleft}{\kern0pt}\isavar{cs}\ {\isacharbang}{\kern0pt}\ \isabound{m}{\isacharparenright}{\kern0pt}\ {\isacharparenleft}{\kern0pt}\isavar{cs{\isacharprime}{\kern0pt}}\ {\isacharbang}{\kern0pt}\ \isabound{m}{\isacharparenright}{\kern0pt}\ {\isacharparenleft}{\kern0pt}\isavar{jiT}\ {\isacharparenleft}{\kern0pt}\isavar{jFinEl}\ \isavar{k}\ \isabound{m}{\isacharparenright}{\kern0pt}\ \isavar{C}{\isacharparenright}{\kern0pt}{\isacharsemicolon}{\kern0pt}\ \isaconst{gml{\isacharunderscore}{\kern0pt}jsig{\isachardot}{\kern0pt}gml{\isacharunderscore}{\kern0pt}ElEq}\ \isavar{sS}\ \isavar{sEq}\ \isavar{sMem}\ \isavar{W}\ \isavar{ent}\ \isavar{cT}\ \isavar{cO}\ \isavar{gU}\ \isavar{gBase}\ \isavar{{\isasymGamma}}\ \isavar{c}\ \isavar{c{\isacharprime}{\kern0pt}}\ {\isacharparenleft}{\kern0pt}\isavar{jFin}\ \isavar{k}{\isacharparenright}{\kern0pt}{\isasymrbrakk}\ {\isasymLongrightarrow}\ \isaconst{gml{\isacharunderscore}{\kern0pt}jsig{\isachardot}{\kern0pt}gml{\isacharunderscore}{\kern0pt}ElEq}\ \isavar{sS}\ \isavar{sEq}\ \isavar{sMem}\ \isavar{W}\ \isavar{ent}\ \isavar{cT}\ \isavar{cO}\ \isavar{gU}\ \isavar{gBase}\ \isavar{{\isasymGamma}}\ {\isacharparenleft}{\kern0pt}\isavar{jFinRec}\ \isavar{k}\ \isavar{C}\ \isavar{cs}\ \isavar{c}{\isacharparenright}{\kern0pt}\ {\isacharparenleft}{\kern0pt}\isavar{jFinRec}\ \isavar{k}\ \isavar{C{\isacharprime}{\kern0pt}}\ \isavar{cs{\isacharprime}{\kern0pt}}\ \isavar{c{\isacharprime}{\kern0pt}}{\isacharparenright}{\kern0pt}\ {\isacharparenleft}{\kern0pt}\isavar{jiT}\ \isavar{c}\ \isavar{C}{\isacharparenright}{\kern0pt}\isasep\isanewline%
}%
\SNIP{Hybrids-Paper-Statements:thm:gml-s-fin-rules+1-5}{%
{\isasymlbrakk}\isaconst{gml{\isacharunderscore}{\kern0pt}jfin}\ \isavar{sS}\ \isavar{sEq}\ \isavar{sMem}\ \isavar{sAll}\ \isavar{W}\ \isavar{HS}\ \isavar{ent}\ \isavar{cT}\ \isavar{cO}\ \isavar{jsT}\ \isavar{jsO}\ \isavar{jV}\ \isavar{jlT}\ \isavar{jlO}\ \isavar{jiT}\ \isavar{jiO}\ \isavar{ji{\isadigit{2}}O}\ \isavar{gU}\ \isavar{gFin}\ \isavar{gFinEl}\ \isavar{gFinRec}\ \isavar{jFin}\ \isavar{jFinEl}\ \isavar{jFinRec}{\isacharsemicolon}{\kern0pt}\ \isaconst{gml{\isacharunderscore}{\kern0pt}jsig{\isachardot}{\kern0pt}gml{\isacharunderscore}{\kern0pt}Ty}\ \isavar{sS}\ \isavar{sMem}\ \isavar{W}\ \isavar{ent}\ \isavar{cT}\ \isavar{gU}\ \isavar{gBase}\ {\isacharparenleft}{\kern0pt}\isavar{jFin}\ \isavar{k}\ {\isacharhash}{\kern0pt}\ \isavar{{\isasymGamma}}{\isacharparenright}{\kern0pt}\ \isavar{C}{\isacharsemicolon}{\kern0pt}\ \isaconst{length}\ \isavar{cs}\ {\isacharequal}{\kern0pt}\ \isavar{k}{\isacharsemicolon}{\kern0pt}\ {\isasymAnd}\isabound{m}{\isachardot}{\kern0pt}\ \isabound{m}\ {\isacharless}{\kern0pt}\ \isavar{k}\ {\isasymLongrightarrow}\ \isaconst{gml{\isacharunderscore}{\kern0pt}jsig{\isachardot}{\kern0pt}gml{\isacharunderscore}{\kern0pt}El}\ \isavar{sS}\ \isavar{sMem}\ \isavar{W}\ \isavar{ent}\ \isavar{cT}\ \isavar{cO}\ \isavar{gU}\ \isavar{gBase}\ \isavar{{\isasymGamma}}\ {\isacharparenleft}{\kern0pt}\isavar{cs}\ {\isacharbang}{\kern0pt}\ \isabound{m}{\isacharparenright}{\kern0pt}\ {\isacharparenleft}{\kern0pt}\isavar{jiT}\ {\isacharparenleft}{\kern0pt}\isavar{jFinEl}\ \isavar{k}\ \isabound{m}{\isacharparenright}{\kern0pt}\ \isavar{C}{\isacharparenright}{\kern0pt}{\isacharsemicolon}{\kern0pt}\ \isavar{j}\ {\isacharless}{\kern0pt}\ \isavar{k}{\isasymrbrakk}\ {\isasymLongrightarrow}\ \isaconst{gml{\isacharunderscore}{\kern0pt}jsig{\isachardot}{\kern0pt}gml{\isacharunderscore}{\kern0pt}ElEq}\ \isavar{sS}\ \isavar{sEq}\ \isavar{sMem}\ \isavar{W}\ \isavar{ent}\ \isavar{cT}\ \isavar{cO}\ \isavar{gU}\ \isavar{gBase}\ \isavar{{\isasymGamma}}\ {\isacharparenleft}{\kern0pt}\isavar{jFinRec}\ \isavar{k}\ \isavar{C}\ \isavar{cs}\ {\isacharparenleft}{\kern0pt}\isavar{jFinEl}\ \isavar{k}\ \isavar{j}{\isacharparenright}{\kern0pt}{\isacharparenright}{\kern0pt}\ {\isacharparenleft}{\kern0pt}\isavar{cs}\ {\isacharbang}{\kern0pt}\ \isavar{j}{\isacharparenright}{\kern0pt}\ {\isacharparenleft}{\kern0pt}\isavar{jiT}\ {\isacharparenleft}{\kern0pt}\isavar{jFinEl}\ \isavar{k}\ \isavar{j}{\isacharparenright}{\kern0pt}\ \isavar{C}{\isacharparenright}{\kern0pt}}%
}%
\SNIP{Hybrids-Paper-Statements:context:gml-jid+1-0}{%
\isakeywordONE{context}\isamarkupfalse%
\ gml{\isacharunderscore}{\kern0pt}jid%
}%
\SNIP{Hybrids-Paper-Statements:thm:gml-s-id-rules+1-0}{%
\isakeywordONE{thm}\isamarkupfalse%
\ gml{\isacharunderscore}{\kern0pt}s{\isacharunderscore}{\kern0pt}id{\isacharunderscore}{\kern0pt}rules%
\isanewline%
}%
\SNIP{Hybrids-Paper-Statements:thm:gml-s-id-rules+1-1}{%
\isa{{\isasymlbrakk}\isaconst{gml{\isacharunderscore}{\kern0pt}jid}\ \isavar{sS}\ \isavar{sEq}\ \isavar{sMem}\ \isavar{sAll}\ \isavar{W}\ \isavar{HS}\ \isavar{ent}\ \isavar{cT}\ \isavar{cO}\ \isavar{jsT}\ \isavar{jsO}\ \isavar{jV}\ \isavar{jlT}\ \isavar{jlO}\ \isavar{jiT}\ \isavar{jiO}\ \isavar{ji{\isadigit{2}}O}\ \isavar{gU}\ \isavar{gId}\ \isavar{gRefl}\ \isavar{jId}\ \isavar{jRefl}{\isacharsemicolon}{\kern0pt}\ \isaconst{gml{\isacharunderscore}{\kern0pt}jsig{\isachardot}{\kern0pt}gml{\isacharunderscore}{\kern0pt}Ty}\ \isavar{sS}\ \isavar{sMem}\ \isavar{W}\ \isavar{ent}\ \isavar{cT}\ \isavar{gU}\ \isavar{gBase}\ \isavar{{\isasymGamma}}\ \isavar{A}{\isacharsemicolon}{\kern0pt}\ \isaconst{gml{\isacharunderscore}{\kern0pt}jsig{\isachardot}{\kern0pt}gml{\isacharunderscore}{\kern0pt}El}\ \isavar{sS}\ \isavar{sMem}\ \isavar{W}\ \isavar{ent}\ \isavar{cT}\ \isavar{cO}\ \isavar{gU}\ \isavar{gBase}\ \isavar{{\isasymGamma}}\ \isavar{a}\ \isavar{A}{\isacharsemicolon}{\kern0pt}\ \isaconst{gml{\isacharunderscore}{\kern0pt}jsig{\isachardot}{\kern0pt}gml{\isacharunderscore}{\kern0pt}El}\ \isavar{sS}\ \isavar{sMem}\ \isavar{W}\ \isavar{ent}\ \isavar{cT}\ \isavar{cO}\ \isavar{gU}\ \isavar{gBase}\ \isavar{{\isasymGamma}}\ \isavar{b}\ \isavar{A}{\isasymrbrakk}\ {\isasymLongrightarrow}\ \isaconst{gml{\isacharunderscore}{\kern0pt}jsig{\isachardot}{\kern0pt}gml{\isacharunderscore}{\kern0pt}Ty}\ \isavar{sS}\ \isavar{sMem}\ \isavar{W}\ \isavar{ent}\ \isavar{cT}\ \isavar{gU}\ \isavar{gBase}\ \isavar{{\isasymGamma}}\ {\isacharparenleft}{\kern0pt}\isavar{jId}\ \isavar{A}\ \isavar{a}\ \isavar{b}{\isacharparenright}{\kern0pt}\isasep\isanewline%
}%
\SNIP{Hybrids-Paper-Statements:thm:gml-s-id-rules+1-2}{%
{\isasymlbrakk}\isaconst{gml{\isacharunderscore}{\kern0pt}jid}\ \isavar{sS}\ \isavar{sEq}\ \isavar{sMem}\ \isavar{sAll}\ \isavar{W}\ \isavar{HS}\ \isavar{ent}\ \isavar{cT}\ \isavar{cO}\ \isavar{jsT}\ \isavar{jsO}\ \isavar{jV}\ \isavar{jlT}\ \isavar{jlO}\ \isavar{jiT}\ \isavar{jiO}\ \isavar{ji{\isadigit{2}}O}\ \isavar{gU}\ \isavar{gId}\ \isavar{gRefl}\ \isavar{jId}\ \isavar{jRefl}{\isacharsemicolon}{\kern0pt}\ \isaconst{gml{\isacharunderscore}{\kern0pt}jsig{\isachardot}{\kern0pt}gml{\isacharunderscore}{\kern0pt}TyEq}\ \isavar{sS}\ \isavar{sEq}\ \isavar{sMem}\ \isavar{W}\ \isavar{ent}\ \isavar{cT}\ \isavar{gU}\ \isavar{gBase}\ \isavar{{\isasymGamma}}\ \isavar{A}\ \isavar{A{\isacharprime}{\kern0pt}}{\isacharsemicolon}{\kern0pt}\ \isaconst{gml{\isacharunderscore}{\kern0pt}jsig{\isachardot}{\kern0pt}gml{\isacharunderscore}{\kern0pt}ElEq}\ \isavar{sS}\ \isavar{sEq}\ \isavar{sMem}\ \isavar{W}\ \isavar{ent}\ \isavar{cT}\ \isavar{cO}\ \isavar{gU}\ \isavar{gBase}\ \isavar{{\isasymGamma}}\ \isavar{a}\ \isavar{a{\isacharprime}{\kern0pt}}\ \isavar{A}{\isacharsemicolon}{\kern0pt}\ \isaconst{gml{\isacharunderscore}{\kern0pt}jsig{\isachardot}{\kern0pt}gml{\isacharunderscore}{\kern0pt}ElEq}\ \isavar{sS}\ \isavar{sEq}\ \isavar{sMem}\ \isavar{W}\ \isavar{ent}\ \isavar{cT}\ \isavar{cO}\ \isavar{gU}\ \isavar{gBase}\ \isavar{{\isasymGamma}}\ \isavar{b}\ \isavar{b{\isacharprime}{\kern0pt}}\ \isavar{A}{\isasymrbrakk}\ {\isasymLongrightarrow}\ \isaconst{gml{\isacharunderscore}{\kern0pt}jsig{\isachardot}{\kern0pt}gml{\isacharunderscore}{\kern0pt}TyEq}\ \isavar{sS}\ \isavar{sEq}\ \isavar{sMem}\ \isavar{W}\ \isavar{ent}\ \isavar{cT}\ \isavar{gU}\ \isavar{gBase}\ \isavar{{\isasymGamma}}\ {\isacharparenleft}{\kern0pt}\isavar{jId}\ \isavar{A}\ \isavar{a}\ \isavar{b}{\isacharparenright}{\kern0pt}\ {\isacharparenleft}{\kern0pt}\isavar{jId}\ \isavar{A{\isacharprime}{\kern0pt}}\ \isavar{a{\isacharprime}{\kern0pt}}\ \isavar{b{\isacharprime}{\kern0pt}}{\isacharparenright}{\kern0pt}\isasep\isanewline%
}%
\SNIP{Hybrids-Paper-Statements:thm:gml-s-id-rules+1-3}{%
{\isasymlbrakk}\isaconst{gml{\isacharunderscore}{\kern0pt}jid}\ \isavar{sS}\ \isavar{sEq}\ \isavar{sMem}\ \isavar{sAll}\ \isavar{W}\ \isavar{HS}\ \isavar{ent}\ \isavar{cT}\ \isavar{cO}\ \isavar{jsT}\ \isavar{jsO}\ \isavar{jV}\ \isavar{jlT}\ \isavar{jlO}\ \isavar{jiT}\ \isavar{jiO}\ \isavar{ji{\isadigit{2}}O}\ \isavar{gU}\ \isavar{gId}\ \isavar{gRefl}\ \isavar{jId}\ \isavar{jRefl}{\isacharsemicolon}{\kern0pt}\ \isaconst{gml{\isacharunderscore}{\kern0pt}jsig{\isachardot}{\kern0pt}gml{\isacharunderscore}{\kern0pt}El}\ \isavar{sS}\ \isavar{sMem}\ \isavar{W}\ \isavar{ent}\ \isavar{cT}\ \isavar{cO}\ \isavar{gU}\ \isavar{gBase}\ \isavar{{\isasymGamma}}\ \isavar{a}\ \isavar{A}{\isasymrbrakk}\ {\isasymLongrightarrow}\ \isaconst{gml{\isacharunderscore}{\kern0pt}jsig{\isachardot}{\kern0pt}gml{\isacharunderscore}{\kern0pt}El}\ \isavar{sS}\ \isavar{sMem}\ \isavar{W}\ \isavar{ent}\ \isavar{cT}\ \isavar{cO}\ \isavar{gU}\ \isavar{gBase}\ \isavar{{\isasymGamma}}\ \isavar{jRefl}\ {\isacharparenleft}{\kern0pt}\isavar{jId}\ \isavar{A}\ \isavar{a}\ \isavar{a}{\isacharparenright}{\kern0pt}\isasep\isanewline%
}%
\SNIP{Hybrids-Paper-Statements:thm:gml-s-id-rules+1-4}{%
{\isasymlbrakk}\isaconst{gml{\isacharunderscore}{\kern0pt}jid}\ \isavar{sS}\ \isavar{sEq}\ \isavar{sMem}\ \isavar{sAll}\ \isavar{W}\ \isavar{HS}\ \isavar{ent}\ \isavar{cT}\ \isavar{cO}\ \isavar{jsT}\ \isavar{jsO}\ \isavar{jV}\ \isavar{jlT}\ \isavar{jlO}\ \isavar{jiT}\ \isavar{jiO}\ \isavar{ji{\isadigit{2}}O}\ \isavar{gU}\ \isavar{gId}\ \isavar{gRefl}\ \isavar{jId}\ \isavar{jRefl}{\isacharsemicolon}{\kern0pt}\ \isaconst{gml{\isacharunderscore}{\kern0pt}jsig{\isachardot}{\kern0pt}gml{\isacharunderscore}{\kern0pt}El}\ \isavar{sS}\ \isavar{sMem}\ \isavar{W}\ \isavar{ent}\ \isavar{cT}\ \isavar{cO}\ \isavar{gU}\ \isavar{gBase}\ \isavar{{\isasymGamma}}\ \isavar{c}\ {\isacharparenleft}{\kern0pt}\isavar{jId}\ \isavar{A}\ \isavar{a}\ \isavar{b}{\isacharparenright}{\kern0pt}{\isacharsemicolon}{\kern0pt}\ \isaconst{gml{\isacharunderscore}{\kern0pt}jsig{\isachardot}{\kern0pt}gml{\isacharunderscore}{\kern0pt}El}\ \isavar{sS}\ \isavar{sMem}\ \isavar{W}\ \isavar{ent}\ \isavar{cT}\ \isavar{cO}\ \isavar{gU}\ \isavar{gBase}\ \isavar{{\isasymGamma}}\ \isavar{a}\ \isavar{A}{\isacharsemicolon}{\kern0pt}\ \isaconst{gml{\isacharunderscore}{\kern0pt}jsig{\isachardot}{\kern0pt}gml{\isacharunderscore}{\kern0pt}El}\ \isavar{sS}\ \isavar{sMem}\ \isavar{W}\ \isavar{ent}\ \isavar{cT}\ \isavar{cO}\ \isavar{gU}\ \isavar{gBase}\ \isavar{{\isasymGamma}}\ \isavar{b}\ \isavar{A}{\isasymrbrakk}\ {\isasymLongrightarrow}\ \isaconst{gml{\isacharunderscore}{\kern0pt}jsig{\isachardot}{\kern0pt}gml{\isacharunderscore}{\kern0pt}ElEq}\ \isavar{sS}\ \isavar{sEq}\ \isavar{sMem}\ \isavar{W}\ \isavar{ent}\ \isavar{cT}\ \isavar{cO}\ \isavar{gU}\ \isavar{gBase}\ \isavar{{\isasymGamma}}\ \isavar{a}\ \isavar{b}\ \isavar{A}\isasep\isanewline%
}%
\SNIP{Hybrids-Paper-Statements:thm:gml-s-id-rules+1-5}{%
{\isasymlbrakk}\isaconst{gml{\isacharunderscore}{\kern0pt}jid}\ \isavar{sS}\ \isavar{sEq}\ \isavar{sMem}\ \isavar{sAll}\ \isavar{W}\ \isavar{HS}\ \isavar{ent}\ \isavar{cT}\ \isavar{cO}\ \isavar{jsT}\ \isavar{jsO}\ \isavar{jV}\ \isavar{jlT}\ \isavar{jlO}\ \isavar{jiT}\ \isavar{jiO}\ \isavar{ji{\isadigit{2}}O}\ \isavar{gU}\ \isavar{gId}\ \isavar{gRefl}\ \isavar{jId}\ \isavar{jRefl}{\isacharsemicolon}{\kern0pt}\ \isaconst{gml{\isacharunderscore}{\kern0pt}jsig{\isachardot}{\kern0pt}gml{\isacharunderscore}{\kern0pt}El}\ \isavar{sS}\ \isavar{sMem}\ \isavar{W}\ \isavar{ent}\ \isavar{cT}\ \isavar{cO}\ \isavar{gU}\ \isavar{gBase}\ \isavar{{\isasymGamma}}\ \isavar{c}\ {\isacharparenleft}{\kern0pt}\isavar{jId}\ \isavar{A}\ \isavar{a}\ \isavar{b}{\isacharparenright}{\kern0pt}{\isacharsemicolon}{\kern0pt}\ \isaconst{gml{\isacharunderscore}{\kern0pt}jsig{\isachardot}{\kern0pt}gml{\isacharunderscore}{\kern0pt}El}\ \isavar{sS}\ \isavar{sMem}\ \isavar{W}\ \isavar{ent}\ \isavar{cT}\ \isavar{cO}\ \isavar{gU}\ \isavar{gBase}\ \isavar{{\isasymGamma}}\ \isavar{a}\ \isavar{A}{\isacharsemicolon}{\kern0pt}\ \isaconst{gml{\isacharunderscore}{\kern0pt}jsig{\isachardot}{\kern0pt}gml{\isacharunderscore}{\kern0pt}El}\ \isavar{sS}\ \isavar{sMem}\ \isavar{W}\ \isavar{ent}\ \isavar{cT}\ \isavar{cO}\ \isavar{gU}\ \isavar{gBase}\ \isavar{{\isasymGamma}}\ \isavar{b}\ \isavar{A}{\isasymrbrakk}\ {\isasymLongrightarrow}\ \isaconst{gml{\isacharunderscore}{\kern0pt}jsig{\isachardot}{\kern0pt}gml{\isacharunderscore}{\kern0pt}ElEq}\ \isavar{sS}\ \isavar{sEq}\ \isavar{sMem}\ \isavar{W}\ \isavar{ent}\ \isavar{cT}\ \isavar{cO}\ \isavar{gU}\ \isavar{gBase}\ \isavar{{\isasymGamma}}\ \isavar{c}\ \isavar{jRefl}\ {\isacharparenleft}{\kern0pt}\isavar{jId}\ \isavar{A}\ \isavar{a}\ \isavar{b}{\isacharparenright}{\kern0pt}}%
}%
\SNIP{Hybrids-Paper-Statements:context:gml-jnat+1-0}{%
\isakeywordONE{context}\isamarkupfalse%
\ gml{\isacharunderscore}{\kern0pt}jnat%
}%
\SNIP{Hybrids-Paper-Statements:thm:gml-s-nat-rules+1-0}{%
\isakeywordONE{thm}\isamarkupfalse%
\ gml{\isacharunderscore}{\kern0pt}s{\isacharunderscore}{\kern0pt}nat{\isacharunderscore}{\kern0pt}rules%
\isanewline%
}%
\SNIP{Hybrids-Paper-Statements:thm:gml-s-nat-rules+1-1}{%
\isa{\isaconst{gml{\isacharunderscore}{\kern0pt}jnat}\ \isavar{sS}\ \isavar{sEq}\ \isavar{sMem}\ \isavar{sAll}\ \isavar{W}\ \isavar{HS}\ \isavar{ent}\ \isavar{cT}\ \isavar{cO}\ \isavar{jsT}\ \isavar{jsO}\ \isavar{jV}\ \isavar{jlT}\ \isavar{jlO}\ \isavar{jiT}\ \isavar{jiO}\ \isavar{ji{\isadigit{2}}O}\ \isavar{gU}\ \isavar{gNat}\ \isavar{gZero}\ \isavar{gSuc}\ \isavar{gRec}\ \isavar{jNat}\ \isavar{jZero}\ \isavar{jSuc}\ \isavar{jRec}\ \isavar{jmSuc}\ {\isasymLongrightarrow}\ \isaconst{gml{\isacharunderscore}{\kern0pt}jsig{\isachardot}{\kern0pt}gml{\isacharunderscore}{\kern0pt}Ty}\ \isavar{sS}\ \isavar{sMem}\ \isavar{W}\ \isavar{ent}\ \isavar{cT}\ \isavar{gU}\ \isavar{gBase}\ \isavar{{\isasymGamma}}\ \isavar{jNat}\isasep\isanewline%
}%
\SNIP{Hybrids-Paper-Statements:thm:gml-s-nat-rules+1-2}{%
\isaconst{gml{\isacharunderscore}{\kern0pt}jnat}\ \isavar{sS}\ \isavar{sEq}\ \isavar{sMem}\ \isavar{sAll}\ \isavar{W}\ \isavar{HS}\ \isavar{ent}\ \isavar{cT}\ \isavar{cO}\ \isavar{jsT}\ \isavar{jsO}\ \isavar{jV}\ \isavar{jlT}\ \isavar{jlO}\ \isavar{jiT}\ \isavar{jiO}\ \isavar{ji{\isadigit{2}}O}\ \isavar{gU}\ \isavar{gNat}\ \isavar{gZero}\ \isavar{gSuc}\ \isavar{gRec}\ \isavar{jNat}\ \isavar{jZero}\ \isavar{jSuc}\ \isavar{jRec}\ \isavar{jmSuc}\ {\isasymLongrightarrow}\ \isaconst{gml{\isacharunderscore}{\kern0pt}jsig{\isachardot}{\kern0pt}gml{\isacharunderscore}{\kern0pt}El}\ \isavar{sS}\ \isavar{sMem}\ \isavar{W}\ \isavar{ent}\ \isavar{cT}\ \isavar{cO}\ \isavar{gU}\ \isavar{gBase}\ \isavar{{\isasymGamma}}\ \isavar{jZero}\ \isavar{jNat}\isasep\isanewline%
}%
\SNIP{Hybrids-Paper-Statements:thm:gml-s-nat-rules+1-3}{%
{\isasymlbrakk}\isaconst{gml{\isacharunderscore}{\kern0pt}jnat}\ \isavar{sS}\ \isavar{sEq}\ \isavar{sMem}\ \isavar{sAll}\ \isavar{W}\ \isavar{HS}\ \isavar{ent}\ \isavar{cT}\ \isavar{cO}\ \isavar{jsT}\ \isavar{jsO}\ \isavar{jV}\ \isavar{jlT}\ \isavar{jlO}\ \isavar{jiT}\ \isavar{jiO}\ \isavar{ji{\isadigit{2}}O}\ \isavar{gU}\ \isavar{gNat}\ \isavar{gZero}\ \isavar{gSuc}\ \isavar{gRec}\ \isavar{jNat}\ \isavar{jZero}\ \isavar{jSuc}\ \isavar{jRec}\ \isavar{jmSuc}{\isacharsemicolon}{\kern0pt}\ \isaconst{gml{\isacharunderscore}{\kern0pt}jsig{\isachardot}{\kern0pt}gml{\isacharunderscore}{\kern0pt}El}\ \isavar{sS}\ \isavar{sMem}\ \isavar{W}\ \isavar{ent}\ \isavar{cT}\ \isavar{cO}\ \isavar{gU}\ \isavar{gBase}\ \isavar{{\isasymGamma}}\ \isavar{n}\ \isavar{jNat}{\isasymrbrakk}\ {\isasymLongrightarrow}\ \isaconst{gml{\isacharunderscore}{\kern0pt}jsig{\isachardot}{\kern0pt}gml{\isacharunderscore}{\kern0pt}El}\ \isavar{sS}\ \isavar{sMem}\ \isavar{W}\ \isavar{ent}\ \isavar{cT}\ \isavar{cO}\ \isavar{gU}\ \isavar{gBase}\ \isavar{{\isasymGamma}}\ {\isacharparenleft}{\kern0pt}\isavar{jSuc}\ \isavar{n}{\isacharparenright}{\kern0pt}\ \isavar{jNat}\isasep\isanewline%
}%
\SNIP{Hybrids-Paper-Statements:thm:gml-s-nat-rules+1-4}{%
{\isasymlbrakk}\isaconst{gml{\isacharunderscore}{\kern0pt}jnat}\ \isavar{sS}\ \isavar{sEq}\ \isavar{sMem}\ \isavar{sAll}\ \isavar{W}\ \isavar{HS}\ \isavar{ent}\ \isavar{cT}\ \isavar{cO}\ \isavar{jsT}\ \isavar{jsO}\ \isavar{jV}\ \isavar{jlT}\ \isavar{jlO}\ \isavar{jiT}\ \isavar{jiO}\ \isavar{ji{\isadigit{2}}O}\ \isavar{gU}\ \isavar{gNat}\ \isavar{gZero}\ \isavar{gSuc}\ \isavar{gRec}\ \isavar{jNat}\ \isavar{jZero}\ \isavar{jSuc}\ \isavar{jRec}\ \isavar{jmSuc}{\isacharsemicolon}{\kern0pt}\ \isaconst{gml{\isacharunderscore}{\kern0pt}jsig{\isachardot}{\kern0pt}gml{\isacharunderscore}{\kern0pt}ElEq}\ \isavar{sS}\ \isavar{sEq}\ \isavar{sMem}\ \isavar{W}\ \isavar{ent}\ \isavar{cT}\ \isavar{cO}\ \isavar{gU}\ \isavar{gBase}\ \isavar{{\isasymGamma}}\ \isavar{n}\ \isavar{n{\isacharprime}{\kern0pt}}\ \isavar{jNat}{\isasymrbrakk}\ {\isasymLongrightarrow}\ \isaconst{gml{\isacharunderscore}{\kern0pt}jsig{\isachardot}{\kern0pt}gml{\isacharunderscore}{\kern0pt}ElEq}\ \isavar{sS}\ \isavar{sEq}\ \isavar{sMem}\ \isavar{W}\ \isavar{ent}\ \isavar{cT}\ \isavar{cO}\ \isavar{gU}\ \isavar{gBase}\ \isavar{{\isasymGamma}}\ {\isacharparenleft}{\kern0pt}\isavar{jSuc}\ \isavar{n}{\isacharparenright}{\kern0pt}\ {\isacharparenleft}{\kern0pt}\isavar{jSuc}\ \isavar{n{\isacharprime}{\kern0pt}}{\isacharparenright}{\kern0pt}\ \isavar{jNat}\isasep\isanewline%
}%
\SNIP{Hybrids-Paper-Statements:thm:gml-s-nat-rules+1-5}{%
{\isasymlbrakk}\isaconst{gml{\isacharunderscore}{\kern0pt}jnat}\ \isavar{sS}\ \isavar{sEq}\ \isavar{sMem}\ \isavar{sAll}\ \isavar{W}\ \isavar{HS}\ \isavar{ent}\ \isavar{cT}\ \isavar{cO}\ \isavar{jsT}\ \isavar{jsO}\ \isavar{jV}\ \isavar{jlT}\ \isavar{jlO}\ \isavar{jiT}\ \isavar{jiO}\ \isavar{ji{\isadigit{2}}O}\ \isavar{gU}\ \isavar{gNat}\ \isavar{gZero}\ \isavar{gSuc}\ \isavar{gRec}\ \isavar{jNat}\ \isavar{jZero}\ \isavar{jSuc}\ \isavar{jRec}\ \isavar{jmSuc}{\isacharsemicolon}{\kern0pt}\ \isaconst{gml{\isacharunderscore}{\kern0pt}jsig{\isachardot}{\kern0pt}gml{\isacharunderscore}{\kern0pt}Ty}\ \isavar{sS}\ \isavar{sMem}\ \isavar{W}\ \isavar{ent}\ \isavar{cT}\ \isavar{gU}\ \isavar{gBase}\ {\isacharparenleft}{\kern0pt}\isavar{jNat}\ {\isacharhash}{\kern0pt}\ \isavar{{\isasymGamma}}{\isacharparenright}{\kern0pt}\ \isavar{C}{\isacharsemicolon}{\kern0pt}\ \isaconst{gml{\isacharunderscore}{\kern0pt}jsig{\isachardot}{\kern0pt}gml{\isacharunderscore}{\kern0pt}El}\ \isavar{sS}\ \isavar{sMem}\ \isavar{W}\ \isavar{ent}\ \isavar{cT}\ \isavar{cO}\ \isavar{gU}\ \isavar{gBase}\ \isavar{{\isasymGamma}}\ \isavar{z}\ {\isacharparenleft}{\kern0pt}\isavar{jiT}\ \isavar{jZero}\ \isavar{C}{\isacharparenright}{\kern0pt}{\isacharsemicolon}{\kern0pt}\ \isaconst{gml{\isacharunderscore}{\kern0pt}jsig{\isachardot}{\kern0pt}gml{\isacharunderscore}{\kern0pt}El}\ \isavar{sS}\ \isavar{sMem}\ \isavar{W}\ \isavar{ent}\ \isavar{cT}\ \isavar{cO}\ \isavar{gU}\ \isavar{gBase}\ {\isacharparenleft}{\kern0pt}\isavar{C}\ {\isacharhash}{\kern0pt}\ \isavar{jNat}\ {\isacharhash}{\kern0pt}\ \isavar{{\isasymGamma}}{\isacharparenright}{\kern0pt}\ \isavar{s}\ {\isacharparenleft}{\kern0pt}\isavar{jmSuc}\ \isavar{C}{\isacharparenright}{\kern0pt}{\isacharsemicolon}{\kern0pt}\ \isaconst{gml{\isacharunderscore}{\kern0pt}jsig{\isachardot}{\kern0pt}gml{\isacharunderscore}{\kern0pt}El}\ \isavar{sS}\ \isavar{sMem}\ \isavar{W}\ \isavar{ent}\ \isavar{cT}\ \isavar{cO}\ \isavar{gU}\ \isavar{gBase}\ \isavar{{\isasymGamma}}\ \isavar{n}\ \isavar{jNat}{\isasymrbrakk}\ {\isasymLongrightarrow}\ \isaconst{gml{\isacharunderscore}{\kern0pt}jsig{\isachardot}{\kern0pt}gml{\isacharunderscore}{\kern0pt}El}\ \isavar{sS}\ \isavar{sMem}\ \isavar{W}\ \isavar{ent}\ \isavar{cT}\ \isavar{cO}\ \isavar{gU}\ \isavar{gBase}\ \isavar{{\isasymGamma}}\ {\isacharparenleft}{\kern0pt}\isavar{jRec}\ \isavar{C}\ \isavar{z}\ \isavar{s}\ \isavar{n}{\isacharparenright}{\kern0pt}\ {\isacharparenleft}{\kern0pt}\isavar{jiT}\ \isavar{n}\ \isavar{C}{\isacharparenright}{\kern0pt}\isasep\isanewline%
}%
\SNIP{Hybrids-Paper-Statements:thm:gml-s-nat-rules+1-6}{%
{\isasymlbrakk}\isaconst{gml{\isacharunderscore}{\kern0pt}jnat}\ \isavar{sS}\ \isavar{sEq}\ \isavar{sMem}\ \isavar{sAll}\ \isavar{W}\ \isavar{HS}\ \isavar{ent}\ \isavar{cT}\ \isavar{cO}\ \isavar{jsT}\ \isavar{jsO}\ \isavar{jV}\ \isavar{jlT}\ \isavar{jlO}\ \isavar{jiT}\ \isavar{jiO}\ \isavar{ji{\isadigit{2}}O}\ \isavar{gU}\ \isavar{gNat}\ \isavar{gZero}\ \isavar{gSuc}\ \isavar{gRec}\ \isavar{jNat}\ \isavar{jZero}\ \isavar{jSuc}\ \isavar{jRec}\ \isavar{jmSuc}{\isacharsemicolon}{\kern0pt}\ \isaconst{gml{\isacharunderscore}{\kern0pt}jsig{\isachardot}{\kern0pt}gml{\isacharunderscore}{\kern0pt}Ty}\ \isavar{sS}\ \isavar{sMem}\ \isavar{W}\ \isavar{ent}\ \isavar{cT}\ \isavar{gU}\ \isavar{gBase}\ {\isacharparenleft}{\kern0pt}\isavar{jNat}\ {\isacharhash}{\kern0pt}\ \isavar{{\isasymGamma}}{\isacharparenright}{\kern0pt}\ \isavar{C}{\isacharsemicolon}{\kern0pt}\ \isaconst{gml{\isacharunderscore}{\kern0pt}jsig{\isachardot}{\kern0pt}gml{\isacharunderscore}{\kern0pt}TyEq}\ \isavar{sS}\ \isavar{sEq}\ \isavar{sMem}\ \isavar{W}\ \isavar{ent}\ \isavar{cT}\ \isavar{gU}\ \isavar{gBase}\ {\isacharparenleft}{\kern0pt}\isavar{jNat}\ {\isacharhash}{\kern0pt}\ \isavar{{\isasymGamma}}{\isacharparenright}{\kern0pt}\ \isavar{C}\ \isavar{C{\isacharprime}{\kern0pt}}{\isacharsemicolon}{\kern0pt}\ \isaconst{gml{\isacharunderscore}{\kern0pt}jsig{\isachardot}{\kern0pt}gml{\isacharunderscore}{\kern0pt}ElEq}\ \isavar{sS}\ \isavar{sEq}\ \isavar{sMem}\ \isavar{W}\ \isavar{ent}\ \isavar{cT}\ \isavar{cO}\ \isavar{gU}\ \isavar{gBase}\ \isavar{{\isasymGamma}}\ \isavar{z}\ \isavar{z{\isacharprime}{\kern0pt}}\ {\isacharparenleft}{\kern0pt}\isavar{jiT}\ \isavar{jZero}\ \isavar{C}{\isacharparenright}{\kern0pt}{\isacharsemicolon}{\kern0pt}\ \isaconst{gml{\isacharunderscore}{\kern0pt}jsig{\isachardot}{\kern0pt}gml{\isacharunderscore}{\kern0pt}ElEq}\ \isavar{sS}\ \isavar{sEq}\ \isavar{sMem}\ \isavar{W}\ \isavar{ent}\ \isavar{cT}\ \isavar{cO}\ \isavar{gU}\ \isavar{gBase}\ {\isacharparenleft}{\kern0pt}\isavar{C}\ {\isacharhash}{\kern0pt}\ \isavar{jNat}\ {\isacharhash}{\kern0pt}\ \isavar{{\isasymGamma}}{\isacharparenright}{\kern0pt}\ \isavar{s}\ \isavar{s{\isacharprime}{\kern0pt}}\ {\isacharparenleft}{\kern0pt}\isavar{jmSuc}\ \isavar{C}{\isacharparenright}{\kern0pt}{\isacharsemicolon}{\kern0pt}\ \isaconst{gml{\isacharunderscore}{\kern0pt}jsig{\isachardot}{\kern0pt}gml{\isacharunderscore}{\kern0pt}ElEq}\ \isavar{sS}\ \isavar{sEq}\ \isavar{sMem}\ \isavar{W}\ \isavar{ent}\ \isavar{cT}\ \isavar{cO}\ \isavar{gU}\ \isavar{gBase}\ \isavar{{\isasymGamma}}\ \isavar{n}\ \isavar{n{\isacharprime}{\kern0pt}}\ \isavar{jNat}{\isasymrbrakk}\ {\isasymLongrightarrow}\ \isaconst{gml{\isacharunderscore}{\kern0pt}jsig{\isachardot}{\kern0pt}gml{\isacharunderscore}{\kern0pt}ElEq}\ \isavar{sS}\ \isavar{sEq}\ \isavar{sMem}\ \isavar{W}\ \isavar{ent}\ \isavar{cT}\ \isavar{cO}\ \isavar{gU}\ \isavar{gBase}\ \isavar{{\isasymGamma}}\ {\isacharparenleft}{\kern0pt}\isavar{jRec}\ \isavar{C}\ \isavar{z}\ \isavar{s}\ \isavar{n}{\isacharparenright}{\kern0pt}\ {\isacharparenleft}{\kern0pt}\isavar{jRec}\ \isavar{C{\isacharprime}{\kern0pt}}\ \isavar{z{\isacharprime}{\kern0pt}}\ \isavar{s{\isacharprime}{\kern0pt}}\ \isavar{n{\isacharprime}{\kern0pt}}{\isacharparenright}{\kern0pt}\ {\isacharparenleft}{\kern0pt}\isavar{jiT}\ \isavar{n}\ \isavar{C}{\isacharparenright}{\kern0pt}\isasep\isanewline%
}%
\SNIP{Hybrids-Paper-Statements:thm:gml-s-nat-rules+1-7}{%
{\isasymlbrakk}\isaconst{gml{\isacharunderscore}{\kern0pt}jnat}\ \isavar{sS}\ \isavar{sEq}\ \isavar{sMem}\ \isavar{sAll}\ \isavar{W}\ \isavar{HS}\ \isavar{ent}\ \isavar{cT}\ \isavar{cO}\ \isavar{jsT}\ \isavar{jsO}\ \isavar{jV}\ \isavar{jlT}\ \isavar{jlO}\ \isavar{jiT}\ \isavar{jiO}\ \isavar{ji{\isadigit{2}}O}\ \isavar{gU}\ \isavar{gNat}\ \isavar{gZero}\ \isavar{gSuc}\ \isavar{gRec}\ \isavar{jNat}\ \isavar{jZero}\ \isavar{jSuc}\ \isavar{jRec}\ \isavar{jmSuc}{\isacharsemicolon}{\kern0pt}\ \isaconst{gml{\isacharunderscore}{\kern0pt}jsig{\isachardot}{\kern0pt}gml{\isacharunderscore}{\kern0pt}Ty}\ \isavar{sS}\ \isavar{sMem}\ \isavar{W}\ \isavar{ent}\ \isavar{cT}\ \isavar{gU}\ \isavar{gBase}\ {\isacharparenleft}{\kern0pt}\isavar{jNat}\ {\isacharhash}{\kern0pt}\ \isavar{{\isasymGamma}}{\isacharparenright}{\kern0pt}\ \isavar{C}{\isacharsemicolon}{\kern0pt}\ \isaconst{gml{\isacharunderscore}{\kern0pt}jsig{\isachardot}{\kern0pt}gml{\isacharunderscore}{\kern0pt}El}\ \isavar{sS}\ \isavar{sMem}\ \isavar{W}\ \isavar{ent}\ \isavar{cT}\ \isavar{cO}\ \isavar{gU}\ \isavar{gBase}\ \isavar{{\isasymGamma}}\ \isavar{z}\ {\isacharparenleft}{\kern0pt}\isavar{jiT}\ \isavar{jZero}\ \isavar{C}{\isacharparenright}{\kern0pt}{\isacharsemicolon}{\kern0pt}\ \isaconst{gml{\isacharunderscore}{\kern0pt}jsig{\isachardot}{\kern0pt}gml{\isacharunderscore}{\kern0pt}El}\ \isavar{sS}\ \isavar{sMem}\ \isavar{W}\ \isavar{ent}\ \isavar{cT}\ \isavar{cO}\ \isavar{gU}\ \isavar{gBase}\ {\isacharparenleft}{\kern0pt}\isavar{C}\ {\isacharhash}{\kern0pt}\ \isavar{jNat}\ {\isacharhash}{\kern0pt}\ \isavar{{\isasymGamma}}{\isacharparenright}{\kern0pt}\ \isavar{s}\ {\isacharparenleft}{\kern0pt}\isavar{jmSuc}\ \isavar{C}{\isacharparenright}{\kern0pt}{\isasymrbrakk}\ {\isasymLongrightarrow}\ \isaconst{gml{\isacharunderscore}{\kern0pt}jsig{\isachardot}{\kern0pt}gml{\isacharunderscore}{\kern0pt}ElEq}\ \isavar{sS}\ \isavar{sEq}\ \isavar{sMem}\ \isavar{W}\ \isavar{ent}\ \isavar{cT}\ \isavar{cO}\ \isavar{gU}\ \isavar{gBase}\ \isavar{{\isasymGamma}}\ {\isacharparenleft}{\kern0pt}\isavar{jRec}\ \isavar{C}\ \isavar{z}\ \isavar{s}\ \isavar{jZero}{\isacharparenright}{\kern0pt}\ \isavar{z}\ {\isacharparenleft}{\kern0pt}\isavar{jiT}\ \isavar{jZero}\ \isavar{C}{\isacharparenright}{\kern0pt}\isasep\isanewline%
}%
\SNIP{Hybrids-Paper-Statements:thm:gml-s-nat-rules+1-8}{%
{\isasymlbrakk}\isaconst{gml{\isacharunderscore}{\kern0pt}jnat}\ \isavar{sS}\ \isavar{sEq}\ \isavar{sMem}\ \isavar{sAll}\ \isavar{W}\ \isavar{HS}\ \isavar{ent}\ \isavar{cT}\ \isavar{cO}\ \isavar{jsT}\ \isavar{jsO}\ \isavar{jV}\ \isavar{jlT}\ \isavar{jlO}\ \isavar{jiT}\ \isavar{jiO}\ \isavar{ji{\isadigit{2}}O}\ \isavar{gU}\ \isavar{gNat}\ \isavar{gZero}\ \isavar{gSuc}\ \isavar{gRec}\ \isavar{jNat}\ \isavar{jZero}\ \isavar{jSuc}\ \isavar{jRec}\ \isavar{jmSuc}{\isacharsemicolon}{\kern0pt}\ \isaconst{gml{\isacharunderscore}{\kern0pt}jsig{\isachardot}{\kern0pt}gml{\isacharunderscore}{\kern0pt}Ty}\ \isavar{sS}\ \isavar{sMem}\ \isavar{W}\ \isavar{ent}\ \isavar{cT}\ \isavar{gU}\ \isavar{gBase}\ {\isacharparenleft}{\kern0pt}\isavar{jNat}\ {\isacharhash}{\kern0pt}\ \isavar{{\isasymGamma}}{\isacharparenright}{\kern0pt}\ \isavar{C}{\isacharsemicolon}{\kern0pt}\ \isaconst{gml{\isacharunderscore}{\kern0pt}jsig{\isachardot}{\kern0pt}gml{\isacharunderscore}{\kern0pt}El}\ \isavar{sS}\ \isavar{sMem}\ \isavar{W}\ \isavar{ent}\ \isavar{cT}\ \isavar{cO}\ \isavar{gU}\ \isavar{gBase}\ \isavar{{\isasymGamma}}\ \isavar{z}\ {\isacharparenleft}{\kern0pt}\isavar{jiT}\ \isavar{jZero}\ \isavar{C}{\isacharparenright}{\kern0pt}{\isacharsemicolon}{\kern0pt}\ \isaconst{gml{\isacharunderscore}{\kern0pt}jsig{\isachardot}{\kern0pt}gml{\isacharunderscore}{\kern0pt}El}\ \isavar{sS}\ \isavar{sMem}\ \isavar{W}\ \isavar{ent}\ \isavar{cT}\ \isavar{cO}\ \isavar{gU}\ \isavar{gBase}\ {\isacharparenleft}{\kern0pt}\isavar{C}\ {\isacharhash}{\kern0pt}\ \isavar{jNat}\ {\isacharhash}{\kern0pt}\ \isavar{{\isasymGamma}}{\isacharparenright}{\kern0pt}\ \isavar{s}\ {\isacharparenleft}{\kern0pt}\isavar{jmSuc}\ \isavar{C}{\isacharparenright}{\kern0pt}{\isacharsemicolon}{\kern0pt}\ \isaconst{gml{\isacharunderscore}{\kern0pt}jsig{\isachardot}{\kern0pt}gml{\isacharunderscore}{\kern0pt}El}\ \isavar{sS}\ \isavar{sMem}\ \isavar{W}\ \isavar{ent}\ \isavar{cT}\ \isavar{cO}\ \isavar{gU}\ \isavar{gBase}\ \isavar{{\isasymGamma}}\ \isavar{n}\ \isavar{jNat}{\isasymrbrakk}\ {\isasymLongrightarrow}\ \isaconst{gml{\isacharunderscore}{\kern0pt}jsig{\isachardot}{\kern0pt}gml{\isacharunderscore}{\kern0pt}ElEq}\ \isavar{sS}\ \isavar{sEq}\ \isavar{sMem}\ \isavar{W}\ \isavar{ent}\ \isavar{cT}\ \isavar{cO}\ \isavar{gU}\ \isavar{gBase}\ \isavar{{\isasymGamma}}\ {\isacharparenleft}{\kern0pt}\isavar{jRec}\ \isavar{C}\ \isavar{z}\ \isavar{s}\ {\isacharparenleft}{\kern0pt}\isavar{jSuc}\ \isavar{n}{\isacharparenright}{\kern0pt}{\isacharparenright}{\kern0pt}\ {\isacharparenleft}{\kern0pt}\isavar{ji{\isadigit{2}}O}\ \isavar{n}\ {\isacharparenleft}{\kern0pt}\isavar{jRec}\ \isavar{C}\ \isavar{z}\ \isavar{s}\ \isavar{n}{\isacharparenright}{\kern0pt}\ \isavar{s}{\isacharparenright}{\kern0pt}\ {\isacharparenleft}{\kern0pt}\isavar{jiT}\ {\isacharparenleft}{\kern0pt}\isavar{jSuc}\ \isavar{n}{\isacharparenright}{\kern0pt}\ \isavar{C}{\isacharparenright}{\kern0pt}}%
}%
\SNIP{Hybrids-Paper-Statements:context:gml-jpi+1-0}{%
\isakeywordONE{context}\isamarkupfalse%
\ gml{\isacharunderscore}{\kern0pt}jpi%
}%
\SNIP{Hybrids-Paper-Statements:thm:gml-s-pi-rules+1-0}{%
\isakeywordONE{thm}\isamarkupfalse%
\ gml{\isacharunderscore}{\kern0pt}s{\isacharunderscore}{\kern0pt}pi{\isacharunderscore}{\kern0pt}rules%
\isanewline%
}%
\SNIP{Hybrids-Paper-Statements:thm:gml-s-pi-rules+1-1}{%
\isa{{\isasymlbrakk}\isaconst{gml{\isacharunderscore}{\kern0pt}jpi}\ \isavar{sS}\ \isavar{sEq}\ \isavar{sMem}\ \isavar{sAll}\ \isavar{W}\ \isavar{HS}\ \isavar{ent}\ \isavar{cT}\ \isavar{cO}\ \isavar{jsT}\ \isavar{jsO}\ \isavar{jV}\ \isavar{jlT}\ \isavar{jlO}\ \isavar{jiT}\ \isavar{jiO}\ \isavar{ji{\isadigit{2}}O}\ \isavar{gU}\ \isavar{gPi}\ \isavar{gLam}\ \isavar{gApp}\ \isavar{jPi}\ \isavar{jLam}\ \isavar{jApp}{\isacharsemicolon}{\kern0pt}\ \isaconst{gml{\isacharunderscore}{\kern0pt}jsig{\isachardot}{\kern0pt}gml{\isacharunderscore}{\kern0pt}Ty}\ \isavar{sS}\ \isavar{sMem}\ \isavar{W}\ \isavar{ent}\ \isavar{cT}\ \isavar{gU}\ \isavar{gBase}\ \isavar{{\isasymGamma}}\ \isavar{A}{\isacharsemicolon}{\kern0pt}\ \isaconst{gml{\isacharunderscore}{\kern0pt}jsig{\isachardot}{\kern0pt}gml{\isacharunderscore}{\kern0pt}Ty}\ \isavar{sS}\ \isavar{sMem}\ \isavar{W}\ \isavar{ent}\ \isavar{cT}\ \isavar{gU}\ \isavar{gBase}\ {\isacharparenleft}{\kern0pt}\isavar{A}\ {\isacharhash}{\kern0pt}\ \isavar{{\isasymGamma}}{\isacharparenright}{\kern0pt}\ \isavar{B}{\isasymrbrakk}\ {\isasymLongrightarrow}\ \isaconst{gml{\isacharunderscore}{\kern0pt}jsig{\isachardot}{\kern0pt}gml{\isacharunderscore}{\kern0pt}Ty}\ \isavar{sS}\ \isavar{sMem}\ \isavar{W}\ \isavar{ent}\ \isavar{cT}\ \isavar{gU}\ \isavar{gBase}\ \isavar{{\isasymGamma}}\ {\isacharparenleft}{\kern0pt}\isavar{jPi}\ \isavar{A}\ \isavar{B}{\isacharparenright}{\kern0pt}\isasep\isanewline%
}%
\SNIP{Hybrids-Paper-Statements:thm:gml-s-pi-rules+1-2}{%
{\isasymlbrakk}\isaconst{gml{\isacharunderscore}{\kern0pt}jpi}\ \isavar{sS}\ \isavar{sEq}\ \isavar{sMem}\ \isavar{sAll}\ \isavar{W}\ \isavar{HS}\ \isavar{ent}\ \isavar{cT}\ \isavar{cO}\ \isavar{jsT}\ \isavar{jsO}\ \isavar{jV}\ \isavar{jlT}\ \isavar{jlO}\ \isavar{jiT}\ \isavar{jiO}\ \isavar{ji{\isadigit{2}}O}\ \isavar{gU}\ \isavar{gPi}\ \isavar{gLam}\ \isavar{gApp}\ \isavar{jPi}\ \isavar{jLam}\ \isavar{jApp}{\isacharsemicolon}{\kern0pt}\ \isaconst{gml{\isacharunderscore}{\kern0pt}jsig{\isachardot}{\kern0pt}gml{\isacharunderscore}{\kern0pt}Ty}\ \isavar{sS}\ \isavar{sMem}\ \isavar{W}\ \isavar{ent}\ \isavar{cT}\ \isavar{gU}\ \isavar{gBase}\ \isavar{{\isasymGamma}}\ \isavar{A}{\isacharsemicolon}{\kern0pt}\ \isaconst{gml{\isacharunderscore}{\kern0pt}jsig{\isachardot}{\kern0pt}gml{\isacharunderscore}{\kern0pt}El}\ \isavar{sS}\ \isavar{sMem}\ \isavar{W}\ \isavar{ent}\ \isavar{cT}\ \isavar{cO}\ \isavar{gU}\ \isavar{gBase}\ {\isacharparenleft}{\kern0pt}\isavar{A}\ {\isacharhash}{\kern0pt}\ \isavar{{\isasymGamma}}{\isacharparenright}{\kern0pt}\ \isavar{b}\ \isavar{B}{\isasymrbrakk}\ {\isasymLongrightarrow}\ \isaconst{gml{\isacharunderscore}{\kern0pt}jsig{\isachardot}{\kern0pt}gml{\isacharunderscore}{\kern0pt}El}\ \isavar{sS}\ \isavar{sMem}\ \isavar{W}\ \isavar{ent}\ \isavar{cT}\ \isavar{cO}\ \isavar{gU}\ \isavar{gBase}\ \isavar{{\isasymGamma}}\ {\isacharparenleft}{\kern0pt}\isavar{jLam}\ \isavar{A}\ \isavar{b}{\isacharparenright}{\kern0pt}\ {\isacharparenleft}{\kern0pt}\isavar{jPi}\ \isavar{A}\ \isavar{B}{\isacharparenright}{\kern0pt}\isasep\isanewline%
}%
\SNIP{Hybrids-Paper-Statements:thm:gml-s-pi-rules+1-3}{%
{\isasymlbrakk}\isaconst{gml{\isacharunderscore}{\kern0pt}jpi}\ \isavar{sS}\ \isavar{sEq}\ \isavar{sMem}\ \isavar{sAll}\ \isavar{W}\ \isavar{HS}\ \isavar{ent}\ \isavar{cT}\ \isavar{cO}\ \isavar{jsT}\ \isavar{jsO}\ \isavar{jV}\ \isavar{jlT}\ \isavar{jlO}\ \isavar{jiT}\ \isavar{jiO}\ \isavar{ji{\isadigit{2}}O}\ \isavar{gU}\ \isavar{gPi}\ \isavar{gLam}\ \isavar{gApp}\ \isavar{jPi}\ \isavar{jLam}\ \isavar{jApp}{\isacharsemicolon}{\kern0pt}\ \isaconst{gml{\isacharunderscore}{\kern0pt}jsig{\isachardot}{\kern0pt}gml{\isacharunderscore}{\kern0pt}Ty}\ \isavar{sS}\ \isavar{sMem}\ \isavar{W}\ \isavar{ent}\ \isavar{cT}\ \isavar{gU}\ \isavar{gBase}\ {\isacharparenleft}{\kern0pt}\isavar{A}\ {\isacharhash}{\kern0pt}\ \isavar{{\isasymGamma}}{\isacharparenright}{\kern0pt}\ \isavar{B}{\isacharsemicolon}{\kern0pt}\ \isaconst{gml{\isacharunderscore}{\kern0pt}jsig{\isachardot}{\kern0pt}gml{\isacharunderscore}{\kern0pt}El}\ \isavar{sS}\ \isavar{sMem}\ \isavar{W}\ \isavar{ent}\ \isavar{cT}\ \isavar{cO}\ \isavar{gU}\ \isavar{gBase}\ \isavar{{\isasymGamma}}\ \isavar{f}\ {\isacharparenleft}{\kern0pt}\isavar{jPi}\ \isavar{A}\ \isavar{B}{\isacharparenright}{\kern0pt}{\isacharsemicolon}{\kern0pt}\ \isaconst{gml{\isacharunderscore}{\kern0pt}jsig{\isachardot}{\kern0pt}gml{\isacharunderscore}{\kern0pt}El}\ \isavar{sS}\ \isavar{sMem}\ \isavar{W}\ \isavar{ent}\ \isavar{cT}\ \isavar{cO}\ \isavar{gU}\ \isavar{gBase}\ \isavar{{\isasymGamma}}\ \isavar{a}\ \isavar{A}{\isasymrbrakk}\ {\isasymLongrightarrow}\ \isaconst{gml{\isacharunderscore}{\kern0pt}jsig{\isachardot}{\kern0pt}gml{\isacharunderscore}{\kern0pt}El}\ \isavar{sS}\ \isavar{sMem}\ \isavar{W}\ \isavar{ent}\ \isavar{cT}\ \isavar{cO}\ \isavar{gU}\ \isavar{gBase}\ \isavar{{\isasymGamma}}\ {\isacharparenleft}{\kern0pt}\isavar{jApp}\ \isavar{f}\ \isavar{a}{\isacharparenright}{\kern0pt}\ {\isacharparenleft}{\kern0pt}\isavar{jiT}\ \isavar{a}\ \isavar{B}{\isacharparenright}{\kern0pt}\isasep\isanewline%
}%
\SNIP{Hybrids-Paper-Statements:thm:gml-s-pi-rules+1-4}{%
{\isasymlbrakk}\isaconst{gml{\isacharunderscore}{\kern0pt}jpi}\ \isavar{sS}\ \isavar{sEq}\ \isavar{sMem}\ \isavar{sAll}\ \isavar{W}\ \isavar{HS}\ \isavar{ent}\ \isavar{cT}\ \isavar{cO}\ \isavar{jsT}\ \isavar{jsO}\ \isavar{jV}\ \isavar{jlT}\ \isavar{jlO}\ \isavar{jiT}\ \isavar{jiO}\ \isavar{ji{\isadigit{2}}O}\ \isavar{gU}\ \isavar{gPi}\ \isavar{gLam}\ \isavar{gApp}\ \isavar{jPi}\ \isavar{jLam}\ \isavar{jApp}{\isacharsemicolon}{\kern0pt}\ \isaconst{gml{\isacharunderscore}{\kern0pt}jsig{\isachardot}{\kern0pt}gml{\isacharunderscore}{\kern0pt}Ty}\ \isavar{sS}\ \isavar{sMem}\ \isavar{W}\ \isavar{ent}\ \isavar{cT}\ \isavar{gU}\ \isavar{gBase}\ {\isacharparenleft}{\kern0pt}\isavar{A}\ {\isacharhash}{\kern0pt}\ \isavar{{\isasymGamma}}{\isacharparenright}{\kern0pt}\ \isavar{B}{\isacharsemicolon}{\kern0pt}\ \isaconst{gml{\isacharunderscore}{\kern0pt}jsig{\isachardot}{\kern0pt}gml{\isacharunderscore}{\kern0pt}El}\ \isavar{sS}\ \isavar{sMem}\ \isavar{W}\ \isavar{ent}\ \isavar{cT}\ \isavar{cO}\ \isavar{gU}\ \isavar{gBase}\ {\isacharparenleft}{\kern0pt}\isavar{A}\ {\isacharhash}{\kern0pt}\ \isavar{{\isasymGamma}}{\isacharparenright}{\kern0pt}\ \isavar{b}\ \isavar{B}{\isacharsemicolon}{\kern0pt}\ \isaconst{gml{\isacharunderscore}{\kern0pt}jsig{\isachardot}{\kern0pt}gml{\isacharunderscore}{\kern0pt}El}\ \isavar{sS}\ \isavar{sMem}\ \isavar{W}\ \isavar{ent}\ \isavar{cT}\ \isavar{cO}\ \isavar{gU}\ \isavar{gBase}\ \isavar{{\isasymGamma}}\ \isavar{a}\ \isavar{A}{\isasymrbrakk}\ {\isasymLongrightarrow}\ \isaconst{gml{\isacharunderscore}{\kern0pt}jsig{\isachardot}{\kern0pt}gml{\isacharunderscore}{\kern0pt}ElEq}\ \isavar{sS}\ \isavar{sEq}\ \isavar{sMem}\ \isavar{W}\ \isavar{ent}\ \isavar{cT}\ \isavar{cO}\ \isavar{gU}\ \isavar{gBase}\ \isavar{{\isasymGamma}}\ {\isacharparenleft}{\kern0pt}\isavar{jApp}\ {\isacharparenleft}{\kern0pt}\isavar{jLam}\ \isavar{A}\ \isavar{b}{\isacharparenright}{\kern0pt}\ \isavar{a}{\isacharparenright}{\kern0pt}\ {\isacharparenleft}{\kern0pt}\isavar{jiO}\ \isavar{a}\ \isavar{b}{\isacharparenright}{\kern0pt}\ {\isacharparenleft}{\kern0pt}\isavar{jiT}\ \isavar{a}\ \isavar{B}{\isacharparenright}{\kern0pt}\isasep\isanewline%
}%
\SNIP{Hybrids-Paper-Statements:thm:gml-s-pi-rules+1-5}{%
{\isasymlbrakk}\isaconst{gml{\isacharunderscore}{\kern0pt}jpi}\ \isavar{sS}\ \isavar{sEq}\ \isavar{sMem}\ \isavar{sAll}\ \isavar{W}\ \isavar{HS}\ \isavar{ent}\ \isavar{cT}\ \isavar{cO}\ \isavar{jsT}\ \isavar{jsO}\ \isavar{jV}\ \isavar{jlT}\ \isavar{jlO}\ \isavar{jiT}\ \isavar{jiO}\ \isavar{ji{\isadigit{2}}O}\ \isavar{gU}\ \isavar{gPi}\ \isavar{gLam}\ \isavar{gApp}\ \isavar{jPi}\ \isavar{jLam}\ \isavar{jApp}{\isacharsemicolon}{\kern0pt}\ \isaconst{gml{\isacharunderscore}{\kern0pt}jsig{\isachardot}{\kern0pt}gml{\isacharunderscore}{\kern0pt}TyEq}\ \isavar{sS}\ \isavar{sEq}\ \isavar{sMem}\ \isavar{W}\ \isavar{ent}\ \isavar{cT}\ \isavar{gU}\ \isavar{gBase}\ \isavar{{\isasymGamma}}\ \isavar{A}\ \isavar{A{\isacharprime}{\kern0pt}}{\isacharsemicolon}{\kern0pt}\ \isaconst{gml{\isacharunderscore}{\kern0pt}jsig{\isachardot}{\kern0pt}gml{\isacharunderscore}{\kern0pt}TyEq}\ \isavar{sS}\ \isavar{sEq}\ \isavar{sMem}\ \isavar{W}\ \isavar{ent}\ \isavar{cT}\ \isavar{gU}\ \isavar{gBase}\ {\isacharparenleft}{\kern0pt}\isavar{A}\ {\isacharhash}{\kern0pt}\ \isavar{{\isasymGamma}}{\isacharparenright}{\kern0pt}\ \isavar{B}\ \isavar{B{\isacharprime}{\kern0pt}}{\isasymrbrakk}\ {\isasymLongrightarrow}\ \isaconst{gml{\isacharunderscore}{\kern0pt}jsig{\isachardot}{\kern0pt}gml{\isacharunderscore}{\kern0pt}TyEq}\ \isavar{sS}\ \isavar{sEq}\ \isavar{sMem}\ \isavar{W}\ \isavar{ent}\ \isavar{cT}\ \isavar{gU}\ \isavar{gBase}\ \isavar{{\isasymGamma}}\ {\isacharparenleft}{\kern0pt}\isavar{jPi}\ \isavar{A}\ \isavar{B}{\isacharparenright}{\kern0pt}\ {\isacharparenleft}{\kern0pt}\isavar{jPi}\ \isavar{A{\isacharprime}{\kern0pt}}\ \isavar{B{\isacharprime}{\kern0pt}}{\isacharparenright}{\kern0pt}\isasep\isanewline%
}%
\SNIP{Hybrids-Paper-Statements:thm:gml-s-pi-rules+1-6}{%
{\isasymlbrakk}\isaconst{gml{\isacharunderscore}{\kern0pt}jpi}\ \isavar{sS}\ \isavar{sEq}\ \isavar{sMem}\ \isavar{sAll}\ \isavar{W}\ \isavar{HS}\ \isavar{ent}\ \isavar{cT}\ \isavar{cO}\ \isavar{jsT}\ \isavar{jsO}\ \isavar{jV}\ \isavar{jlT}\ \isavar{jlO}\ \isavar{jiT}\ \isavar{jiO}\ \isavar{ji{\isadigit{2}}O}\ \isavar{gU}\ \isavar{gPi}\ \isavar{gLam}\ \isavar{gApp}\ \isavar{jPi}\ \isavar{jLam}\ \isavar{jApp}{\isacharsemicolon}{\kern0pt}\ \isaconst{gml{\isacharunderscore}{\kern0pt}jsig{\isachardot}{\kern0pt}gml{\isacharunderscore}{\kern0pt}Ty}\ \isavar{sS}\ \isavar{sMem}\ \isavar{W}\ \isavar{ent}\ \isavar{cT}\ \isavar{gU}\ \isavar{gBase}\ \isavar{{\isasymGamma}}\ \isavar{A}{\isacharsemicolon}{\kern0pt}\ \isaconst{gml{\isacharunderscore}{\kern0pt}jsig{\isachardot}{\kern0pt}gml{\isacharunderscore}{\kern0pt}ElEq}\ \isavar{sS}\ \isavar{sEq}\ \isavar{sMem}\ \isavar{W}\ \isavar{ent}\ \isavar{cT}\ \isavar{cO}\ \isavar{gU}\ \isavar{gBase}\ {\isacharparenleft}{\kern0pt}\isavar{A}\ {\isacharhash}{\kern0pt}\ \isavar{{\isasymGamma}}{\isacharparenright}{\kern0pt}\ \isavar{b}\ \isavar{b{\isacharprime}{\kern0pt}}\ \isavar{B}{\isasymrbrakk}\ {\isasymLongrightarrow}\ \isaconst{gml{\isacharunderscore}{\kern0pt}jsig{\isachardot}{\kern0pt}gml{\isacharunderscore}{\kern0pt}ElEq}\ \isavar{sS}\ \isavar{sEq}\ \isavar{sMem}\ \isavar{W}\ \isavar{ent}\ \isavar{cT}\ \isavar{cO}\ \isavar{gU}\ \isavar{gBase}\ \isavar{{\isasymGamma}}\ {\isacharparenleft}{\kern0pt}\isavar{jLam}\ \isavar{A}\ \isavar{b}{\isacharparenright}{\kern0pt}\ {\isacharparenleft}{\kern0pt}\isavar{jLam}\ \isavar{A}\ \isavar{b{\isacharprime}{\kern0pt}}{\isacharparenright}{\kern0pt}\ {\isacharparenleft}{\kern0pt}\isavar{jPi}\ \isavar{A}\ \isavar{B}{\isacharparenright}{\kern0pt}\isasep\isanewline%
}%
\SNIP{Hybrids-Paper-Statements:thm:gml-s-pi-rules+1-7}{%
{\isasymlbrakk}\isaconst{gml{\isacharunderscore}{\kern0pt}jpi}\ \isavar{sS}\ \isavar{sEq}\ \isavar{sMem}\ \isavar{sAll}\ \isavar{W}\ \isavar{HS}\ \isavar{ent}\ \isavar{cT}\ \isavar{cO}\ \isavar{jsT}\ \isavar{jsO}\ \isavar{jV}\ \isavar{jlT}\ \isavar{jlO}\ \isavar{jiT}\ \isavar{jiO}\ \isavar{ji{\isadigit{2}}O}\ \isavar{gU}\ \isavar{gPi}\ \isavar{gLam}\ \isavar{gApp}\ \isavar{jPi}\ \isavar{jLam}\ \isavar{jApp}{\isacharsemicolon}{\kern0pt}\ \isaconst{gml{\isacharunderscore}{\kern0pt}jsig{\isachardot}{\kern0pt}gml{\isacharunderscore}{\kern0pt}Ty}\ \isavar{sS}\ \isavar{sMem}\ \isavar{W}\ \isavar{ent}\ \isavar{cT}\ \isavar{gU}\ \isavar{gBase}\ \isavar{{\isasymGamma}}\ \isavar{A}{\isacharsemicolon}{\kern0pt}\ \isaconst{gml{\isacharunderscore}{\kern0pt}jsig{\isachardot}{\kern0pt}gml{\isacharunderscore}{\kern0pt}Ty}\ \isavar{sS}\ \isavar{sMem}\ \isavar{W}\ \isavar{ent}\ \isavar{cT}\ \isavar{gU}\ \isavar{gBase}\ {\isacharparenleft}{\kern0pt}\isavar{A}\ {\isacharhash}{\kern0pt}\ \isavar{{\isasymGamma}}{\isacharparenright}{\kern0pt}\ \isavar{B}{\isacharsemicolon}{\kern0pt}\ \isaconst{gml{\isacharunderscore}{\kern0pt}jsig{\isachardot}{\kern0pt}gml{\isacharunderscore}{\kern0pt}El}\ \isavar{sS}\ \isavar{sMem}\ \isavar{W}\ \isavar{ent}\ \isavar{cT}\ \isavar{cO}\ \isavar{gU}\ \isavar{gBase}\ \isavar{{\isasymGamma}}\ \isavar{f}\ {\isacharparenleft}{\kern0pt}\isavar{jPi}\ \isavar{A}\ \isavar{B}{\isacharparenright}{\kern0pt}{\isasymrbrakk}\ {\isasymLongrightarrow}\ \isaconst{gml{\isacharunderscore}{\kern0pt}jsig{\isachardot}{\kern0pt}gml{\isacharunderscore}{\kern0pt}ElEq}\ \isavar{sS}\ \isavar{sEq}\ \isavar{sMem}\ \isavar{W}\ \isavar{ent}\ \isavar{cT}\ \isavar{cO}\ \isavar{gU}\ \isavar{gBase}\ \isavar{{\isasymGamma}}\ {\isacharparenleft}{\kern0pt}\isavar{jLam}\ \isavar{A}\ {\isacharparenleft}{\kern0pt}\isavar{jApp}\ {\isacharparenleft}{\kern0pt}\isavar{jlO}\ \isavar{f}{\isacharparenright}{\kern0pt}\ {\isacharparenleft}{\kern0pt}\isavar{jV}\ {\isadigit{0}}{\isacharparenright}{\kern0pt}{\isacharparenright}{\kern0pt}{\isacharparenright}{\kern0pt}\ \isavar{f}\ {\isacharparenleft}{\kern0pt}\isavar{jPi}\ \isavar{A}\ \isavar{B}{\isacharparenright}{\kern0pt}\isasep\isanewline%
}%
\SNIP{Hybrids-Paper-Statements:thm:gml-s-pi-rules+1-8}{%
{\isasymlbrakk}\isaconst{gml{\isacharunderscore}{\kern0pt}jpi}\ \isavar{sS}\ \isavar{sEq}\ \isavar{sMem}\ \isavar{sAll}\ \isavar{W}\ \isavar{HS}\ \isavar{ent}\ \isavar{cT}\ \isavar{cO}\ \isavar{jsT}\ \isavar{jsO}\ \isavar{jV}\ \isavar{jlT}\ \isavar{jlO}\ \isavar{jiT}\ \isavar{jiO}\ \isavar{ji{\isadigit{2}}O}\ \isavar{gU}\ \isavar{gPi}\ \isavar{gLam}\ \isavar{gApp}\ \isavar{jPi}\ \isavar{jLam}\ \isavar{jApp}{\isacharsemicolon}{\kern0pt}\ \isaconst{gml{\isacharunderscore}{\kern0pt}jsig{\isachardot}{\kern0pt}gml{\isacharunderscore}{\kern0pt}Ty}\ \isavar{sS}\ \isavar{sMem}\ \isavar{W}\ \isavar{ent}\ \isavar{cT}\ \isavar{gU}\ \isavar{gBase}\ {\isacharparenleft}{\kern0pt}\isavar{A}\ {\isacharhash}{\kern0pt}\ \isavar{{\isasymGamma}}{\isacharparenright}{\kern0pt}\ \isavar{B}{\isacharsemicolon}{\kern0pt}\ \isaconst{gml{\isacharunderscore}{\kern0pt}jsig{\isachardot}{\kern0pt}gml{\isacharunderscore}{\kern0pt}ElEq}\ \isavar{sS}\ \isavar{sEq}\ \isavar{sMem}\ \isavar{W}\ \isavar{ent}\ \isavar{cT}\ \isavar{cO}\ \isavar{gU}\ \isavar{gBase}\ \isavar{{\isasymGamma}}\ \isavar{f}\ \isavar{f{\isacharprime}{\kern0pt}}\ {\isacharparenleft}{\kern0pt}\isavar{jPi}\ \isavar{A}\ \isavar{B}{\isacharparenright}{\kern0pt}{\isacharsemicolon}{\kern0pt}\ \isaconst{gml{\isacharunderscore}{\kern0pt}jsig{\isachardot}{\kern0pt}gml{\isacharunderscore}{\kern0pt}ElEq}\ \isavar{sS}\ \isavar{sEq}\ \isavar{sMem}\ \isavar{W}\ \isavar{ent}\ \isavar{cT}\ \isavar{cO}\ \isavar{gU}\ \isavar{gBase}\ \isavar{{\isasymGamma}}\ \isavar{a}\ \isavar{a{\isacharprime}{\kern0pt}}\ \isavar{A}{\isasymrbrakk}\ {\isasymLongrightarrow}\ \isaconst{gml{\isacharunderscore}{\kern0pt}jsig{\isachardot}{\kern0pt}gml{\isacharunderscore}{\kern0pt}ElEq}\ \isavar{sS}\ \isavar{sEq}\ \isavar{sMem}\ \isavar{W}\ \isavar{ent}\ \isavar{cT}\ \isavar{cO}\ \isavar{gU}\ \isavar{gBase}\ \isavar{{\isasymGamma}}\ {\isacharparenleft}{\kern0pt}\isavar{jApp}\ \isavar{f}\ \isavar{a}{\isacharparenright}{\kern0pt}\ {\isacharparenleft}{\kern0pt}\isavar{jApp}\ \isavar{f{\isacharprime}{\kern0pt}}\ \isavar{a{\isacharprime}{\kern0pt}}{\isacharparenright}{\kern0pt}\ {\isacharparenleft}{\kern0pt}\isavar{jiT}\ \isavar{a}\ \isavar{B}{\isacharparenright}{\kern0pt}}%
}%
\SNIP{Hybrids-Paper-Statements:thm:gml-s-appE+2-0}{%
\isakeywordONE{thm}\isamarkupfalse%
\ gml{\isacharunderscore}{\kern0pt}s{\isacharunderscore}{\kern0pt}appE%
\isanewline%
}%
\SNIP{Hybrids-Paper-Statements:thm:gml-s-appE+2-1}{%
\isa{{\isasymlbrakk}\isaconst{gml{\isacharunderscore}{\kern0pt}jpi}\ \isavar{sS}\ \isavar{sEq}\ \isavar{sMem}\ \isavar{sAll}\ \isavar{W}\ \isavar{HS}\ \isavar{ent}\ \isavar{cT}\ \isavar{cO}\ \isavar{jsT}\ \isavar{jsO}\ \isavar{jV}\ \isavar{jlT}\ \isavar{jlO}\ \isavar{jiT}\ \isavar{jiO}\ \isavar{ji{\isadigit{2}}O}\ \isavar{gU}\ \isavar{gPi}\ \isavar{gLam}\ \isavar{gApp}\ \isavar{jPi}\ \isavar{jLam}\ \isavar{jApp}{\isacharsemicolon}{\kern0pt}\ \isaconst{gml{\isacharunderscore}{\kern0pt}jsig{\isachardot}{\kern0pt}gml{\isacharunderscore}{\kern0pt}Ty}\ \isavar{sS}\ \isavar{sMem}\ \isavar{W}\ \isavar{ent}\ \isavar{cT}\ \isavar{gU}\ \isavar{gBase}\ {\isacharparenleft}{\kern0pt}\isavar{A}\ {\isacharhash}{\kern0pt}\ \isavar{{\isasymGamma}}{\isacharparenright}{\kern0pt}\ \isavar{B}{\isacharsemicolon}{\kern0pt}\ \isaconst{gml{\isacharunderscore}{\kern0pt}jsig{\isachardot}{\kern0pt}gml{\isacharunderscore}{\kern0pt}El}\ \isavar{sS}\ \isavar{sMem}\ \isavar{W}\ \isavar{ent}\ \isavar{cT}\ \isavar{cO}\ \isavar{gU}\ \isavar{gBase}\ \isavar{{\isasymGamma}}\ \isavar{f}\ {\isacharparenleft}{\kern0pt}\isavar{jPi}\ \isavar{A}\ \isavar{B}{\isacharparenright}{\kern0pt}{\isacharsemicolon}{\kern0pt}\ \isaconst{gml{\isacharunderscore}{\kern0pt}jsig{\isachardot}{\kern0pt}gml{\isacharunderscore}{\kern0pt}El}\ \isavar{sS}\ \isavar{sMem}\ \isavar{W}\ \isavar{ent}\ \isavar{cT}\ \isavar{cO}\ \isavar{gU}\ \isavar{gBase}\ \isavar{{\isasymGamma}}\ \isavar{a}\ \isavar{A}{\isasymrbrakk}\ {\isasymLongrightarrow}\ \isaconst{gml{\isacharunderscore}{\kern0pt}jsig{\isachardot}{\kern0pt}gml{\isacharunderscore}{\kern0pt}El}\ \isavar{sS}\ \isavar{sMem}\ \isavar{W}\ \isavar{ent}\ \isavar{cT}\ \isavar{cO}\ \isavar{gU}\ \isavar{gBase}\ \isavar{{\isasymGamma}}\ {\isacharparenleft}{\kern0pt}\isavar{jApp}\ \isavar{f}\ \isavar{a}{\isacharparenright}{\kern0pt}\ {\isacharparenleft}{\kern0pt}\isavar{jiT}\ \isavar{a}\ \isavar{B}{\isacharparenright}{\kern0pt}}%
}%
\SNIP{Hybrids-Paper-Statements:context:gml-jpl+1-0}{%
\isakeywordONE{context}\isamarkupfalse%
\ gml{\isacharunderscore}{\kern0pt}jpl%
}%
\SNIP{Hybrids-Paper-Statements:thm:gml-s-pl-rules+1-0}{%
\isakeywordONE{thm}\isamarkupfalse%
\ gml{\isacharunderscore}{\kern0pt}s{\isacharunderscore}{\kern0pt}pl{\isacharunderscore}{\kern0pt}rules%
\isanewline%
}%
\SNIP{Hybrids-Paper-Statements:thm:gml-s-pl-rules+1-1}{%
\isa{{\isasymlbrakk}\isaconst{gml{\isacharunderscore}{\kern0pt}jpl}\ \isavar{sS}\ \isavar{sEq}\ \isavar{sMem}\ \isavar{sAll}\ \isavar{W}\ \isavar{HS}\ \isavar{ent}\ \isavar{cT}\ \isavar{cO}\ \isavar{jsT}\ \isavar{jsO}\ \isavar{jV}\ \isavar{jlT}\ \isavar{jlO}\ \isavar{jiT}\ \isavar{jiO}\ \isavar{ji{\isadigit{2}}O}\ \isavar{gU}\ \isavar{gPlus}\ \isavar{gInl}\ \isavar{gInr}\ \isavar{gCase}\ \isavar{jPlus}\ \isavar{jInl}\ \isavar{jInr}\ \isavar{jCase}\ \isavar{jmInl}\ \isavar{jmInr}{\isacharsemicolon}{\kern0pt}\ \isaconst{gml{\isacharunderscore}{\kern0pt}jsig{\isachardot}{\kern0pt}gml{\isacharunderscore}{\kern0pt}Ty}\ \isavar{sS}\ \isavar{sMem}\ \isavar{W}\ \isavar{ent}\ \isavar{cT}\ \isavar{gU}\ \isavar{gBase}\ \isavar{{\isasymGamma}}\ \isavar{A}{\isacharsemicolon}{\kern0pt}\ \isaconst{gml{\isacharunderscore}{\kern0pt}jsig{\isachardot}{\kern0pt}gml{\isacharunderscore}{\kern0pt}Ty}\ \isavar{sS}\ \isavar{sMem}\ \isavar{W}\ \isavar{ent}\ \isavar{cT}\ \isavar{gU}\ \isavar{gBase}\ \isavar{{\isasymGamma}}\ \isavar{B}{\isasymrbrakk}\ {\isasymLongrightarrow}\ \isaconst{gml{\isacharunderscore}{\kern0pt}jsig{\isachardot}{\kern0pt}gml{\isacharunderscore}{\kern0pt}Ty}\ \isavar{sS}\ \isavar{sMem}\ \isavar{W}\ \isavar{ent}\ \isavar{cT}\ \isavar{gU}\ \isavar{gBase}\ \isavar{{\isasymGamma}}\ {\isacharparenleft}{\kern0pt}\isavar{jPlus}\ \isavar{A}\ \isavar{B}{\isacharparenright}{\kern0pt}\isasep\isanewline%
}%
\SNIP{Hybrids-Paper-Statements:thm:gml-s-pl-rules+1-2}{%
{\isasymlbrakk}\isaconst{gml{\isacharunderscore}{\kern0pt}jpl}\ \isavar{sS}\ \isavar{sEq}\ \isavar{sMem}\ \isavar{sAll}\ \isavar{W}\ \isavar{HS}\ \isavar{ent}\ \isavar{cT}\ \isavar{cO}\ \isavar{jsT}\ \isavar{jsO}\ \isavar{jV}\ \isavar{jlT}\ \isavar{jlO}\ \isavar{jiT}\ \isavar{jiO}\ \isavar{ji{\isadigit{2}}O}\ \isavar{gU}\ \isavar{gPlus}\ \isavar{gInl}\ \isavar{gInr}\ \isavar{gCase}\ \isavar{jPlus}\ \isavar{jInl}\ \isavar{jInr}\ \isavar{jCase}\ \isavar{jmInl}\ \isavar{jmInr}{\isacharsemicolon}{\kern0pt}\ \isaconst{gml{\isacharunderscore}{\kern0pt}jsig{\isachardot}{\kern0pt}gml{\isacharunderscore}{\kern0pt}TyEq}\ \isavar{sS}\ \isavar{sEq}\ \isavar{sMem}\ \isavar{W}\ \isavar{ent}\ \isavar{cT}\ \isavar{gU}\ \isavar{gBase}\ \isavar{{\isasymGamma}}\ \isavar{A}\ \isavar{A{\isacharprime}{\kern0pt}}{\isacharsemicolon}{\kern0pt}\ \isaconst{gml{\isacharunderscore}{\kern0pt}jsig{\isachardot}{\kern0pt}gml{\isacharunderscore}{\kern0pt}TyEq}\ \isavar{sS}\ \isavar{sEq}\ \isavar{sMem}\ \isavar{W}\ \isavar{ent}\ \isavar{cT}\ \isavar{gU}\ \isavar{gBase}\ \isavar{{\isasymGamma}}\ \isavar{B}\ \isavar{B{\isacharprime}{\kern0pt}}{\isasymrbrakk}\ {\isasymLongrightarrow}\ \isaconst{gml{\isacharunderscore}{\kern0pt}jsig{\isachardot}{\kern0pt}gml{\isacharunderscore}{\kern0pt}TyEq}\ \isavar{sS}\ \isavar{sEq}\ \isavar{sMem}\ \isavar{W}\ \isavar{ent}\ \isavar{cT}\ \isavar{gU}\ \isavar{gBase}\ \isavar{{\isasymGamma}}\ {\isacharparenleft}{\kern0pt}\isavar{jPlus}\ \isavar{A}\ \isavar{B}{\isacharparenright}{\kern0pt}\ {\isacharparenleft}{\kern0pt}\isavar{jPlus}\ \isavar{A{\isacharprime}{\kern0pt}}\ \isavar{B{\isacharprime}{\kern0pt}}{\isacharparenright}{\kern0pt}\isasep\isanewline%
}%
\SNIP{Hybrids-Paper-Statements:thm:gml-s-pl-rules+1-3}{%
{\isasymlbrakk}\isaconst{gml{\isacharunderscore}{\kern0pt}jpl}\ \isavar{sS}\ \isavar{sEq}\ \isavar{sMem}\ \isavar{sAll}\ \isavar{W}\ \isavar{HS}\ \isavar{ent}\ \isavar{cT}\ \isavar{cO}\ \isavar{jsT}\ \isavar{jsO}\ \isavar{jV}\ \isavar{jlT}\ \isavar{jlO}\ \isavar{jiT}\ \isavar{jiO}\ \isavar{ji{\isadigit{2}}O}\ \isavar{gU}\ \isavar{gPlus}\ \isavar{gInl}\ \isavar{gInr}\ \isavar{gCase}\ \isavar{jPlus}\ \isavar{jInl}\ \isavar{jInr}\ \isavar{jCase}\ \isavar{jmInl}\ \isavar{jmInr}{\isacharsemicolon}{\kern0pt}\ \isaconst{gml{\isacharunderscore}{\kern0pt}jsig{\isachardot}{\kern0pt}gml{\isacharunderscore}{\kern0pt}Ty}\ \isavar{sS}\ \isavar{sMem}\ \isavar{W}\ \isavar{ent}\ \isavar{cT}\ \isavar{gU}\ \isavar{gBase}\ \isavar{{\isasymGamma}}\ \isavar{B}{\isacharsemicolon}{\kern0pt}\ \isaconst{gml{\isacharunderscore}{\kern0pt}jsig{\isachardot}{\kern0pt}gml{\isacharunderscore}{\kern0pt}El}\ \isavar{sS}\ \isavar{sMem}\ \isavar{W}\ \isavar{ent}\ \isavar{cT}\ \isavar{cO}\ \isavar{gU}\ \isavar{gBase}\ \isavar{{\isasymGamma}}\ \isavar{a}\ \isavar{A}{\isasymrbrakk}\ {\isasymLongrightarrow}\ \isaconst{gml{\isacharunderscore}{\kern0pt}jsig{\isachardot}{\kern0pt}gml{\isacharunderscore}{\kern0pt}El}\ \isavar{sS}\ \isavar{sMem}\ \isavar{W}\ \isavar{ent}\ \isavar{cT}\ \isavar{cO}\ \isavar{gU}\ \isavar{gBase}\ \isavar{{\isasymGamma}}\ {\isacharparenleft}{\kern0pt}\isavar{jInl}\ \isavar{a}{\isacharparenright}{\kern0pt}\ {\isacharparenleft}{\kern0pt}\isavar{jPlus}\ \isavar{A}\ \isavar{B}{\isacharparenright}{\kern0pt}\isasep\isanewline%
}%
\SNIP{Hybrids-Paper-Statements:thm:gml-s-pl-rules+1-4}{%
{\isasymlbrakk}\isaconst{gml{\isacharunderscore}{\kern0pt}jpl}\ \isavar{sS}\ \isavar{sEq}\ \isavar{sMem}\ \isavar{sAll}\ \isavar{W}\ \isavar{HS}\ \isavar{ent}\ \isavar{cT}\ \isavar{cO}\ \isavar{jsT}\ \isavar{jsO}\ \isavar{jV}\ \isavar{jlT}\ \isavar{jlO}\ \isavar{jiT}\ \isavar{jiO}\ \isavar{ji{\isadigit{2}}O}\ \isavar{gU}\ \isavar{gPlus}\ \isavar{gInl}\ \isavar{gInr}\ \isavar{gCase}\ \isavar{jPlus}\ \isavar{jInl}\ \isavar{jInr}\ \isavar{jCase}\ \isavar{jmInl}\ \isavar{jmInr}{\isacharsemicolon}{\kern0pt}\ \isaconst{gml{\isacharunderscore}{\kern0pt}jsig{\isachardot}{\kern0pt}gml{\isacharunderscore}{\kern0pt}Ty}\ \isavar{sS}\ \isavar{sMem}\ \isavar{W}\ \isavar{ent}\ \isavar{cT}\ \isavar{gU}\ \isavar{gBase}\ \isavar{{\isasymGamma}}\ \isavar{A}{\isacharsemicolon}{\kern0pt}\ \isaconst{gml{\isacharunderscore}{\kern0pt}jsig{\isachardot}{\kern0pt}gml{\isacharunderscore}{\kern0pt}El}\ \isavar{sS}\ \isavar{sMem}\ \isavar{W}\ \isavar{ent}\ \isavar{cT}\ \isavar{cO}\ \isavar{gU}\ \isavar{gBase}\ \isavar{{\isasymGamma}}\ \isavar{b}\ \isavar{B}{\isasymrbrakk}\ {\isasymLongrightarrow}\ \isaconst{gml{\isacharunderscore}{\kern0pt}jsig{\isachardot}{\kern0pt}gml{\isacharunderscore}{\kern0pt}El}\ \isavar{sS}\ \isavar{sMem}\ \isavar{W}\ \isavar{ent}\ \isavar{cT}\ \isavar{cO}\ \isavar{gU}\ \isavar{gBase}\ \isavar{{\isasymGamma}}\ {\isacharparenleft}{\kern0pt}\isavar{jInr}\ \isavar{b}{\isacharparenright}{\kern0pt}\ {\isacharparenleft}{\kern0pt}\isavar{jPlus}\ \isavar{A}\ \isavar{B}{\isacharparenright}{\kern0pt}\isasep\isanewline%
}%
\SNIP{Hybrids-Paper-Statements:thm:gml-s-pl-rules+1-5}{%
{\isasymlbrakk}\isaconst{gml{\isacharunderscore}{\kern0pt}jpl}\ \isavar{sS}\ \isavar{sEq}\ \isavar{sMem}\ \isavar{sAll}\ \isavar{W}\ \isavar{HS}\ \isavar{ent}\ \isavar{cT}\ \isavar{cO}\ \isavar{jsT}\ \isavar{jsO}\ \isavar{jV}\ \isavar{jlT}\ \isavar{jlO}\ \isavar{jiT}\ \isavar{jiO}\ \isavar{ji{\isadigit{2}}O}\ \isavar{gU}\ \isavar{gPlus}\ \isavar{gInl}\ \isavar{gInr}\ \isavar{gCase}\ \isavar{jPlus}\ \isavar{jInl}\ \isavar{jInr}\ \isavar{jCase}\ \isavar{jmInl}\ \isavar{jmInr}{\isacharsemicolon}{\kern0pt}\ \isaconst{gml{\isacharunderscore}{\kern0pt}jsig{\isachardot}{\kern0pt}gml{\isacharunderscore}{\kern0pt}Ty}\ \isavar{sS}\ \isavar{sMem}\ \isavar{W}\ \isavar{ent}\ \isavar{cT}\ \isavar{gU}\ \isavar{gBase}\ \isavar{{\isasymGamma}}\ \isavar{B}{\isacharsemicolon}{\kern0pt}\ \isaconst{gml{\isacharunderscore}{\kern0pt}jsig{\isachardot}{\kern0pt}gml{\isacharunderscore}{\kern0pt}ElEq}\ \isavar{sS}\ \isavar{sEq}\ \isavar{sMem}\ \isavar{W}\ \isavar{ent}\ \isavar{cT}\ \isavar{cO}\ \isavar{gU}\ \isavar{gBase}\ \isavar{{\isasymGamma}}\ \isavar{a}\ \isavar{a{\isacharprime}{\kern0pt}}\ \isavar{A}{\isasymrbrakk}\ {\isasymLongrightarrow}\ \isaconst{gml{\isacharunderscore}{\kern0pt}jsig{\isachardot}{\kern0pt}gml{\isacharunderscore}{\kern0pt}ElEq}\ \isavar{sS}\ \isavar{sEq}\ \isavar{sMem}\ \isavar{W}\ \isavar{ent}\ \isavar{cT}\ \isavar{cO}\ \isavar{gU}\ \isavar{gBase}\ \isavar{{\isasymGamma}}\ {\isacharparenleft}{\kern0pt}\isavar{jInl}\ \isavar{a}{\isacharparenright}{\kern0pt}\ {\isacharparenleft}{\kern0pt}\isavar{jInl}\ \isavar{a{\isacharprime}{\kern0pt}}{\isacharparenright}{\kern0pt}\ {\isacharparenleft}{\kern0pt}\isavar{jPlus}\ \isavar{A}\ \isavar{B}{\isacharparenright}{\kern0pt}\isasep\isanewline%
}%
\SNIP{Hybrids-Paper-Statements:thm:gml-s-pl-rules+1-6}{%
{\isasymlbrakk}\isaconst{gml{\isacharunderscore}{\kern0pt}jpl}\ \isavar{sS}\ \isavar{sEq}\ \isavar{sMem}\ \isavar{sAll}\ \isavar{W}\ \isavar{HS}\ \isavar{ent}\ \isavar{cT}\ \isavar{cO}\ \isavar{jsT}\ \isavar{jsO}\ \isavar{jV}\ \isavar{jlT}\ \isavar{jlO}\ \isavar{jiT}\ \isavar{jiO}\ \isavar{ji{\isadigit{2}}O}\ \isavar{gU}\ \isavar{gPlus}\ \isavar{gInl}\ \isavar{gInr}\ \isavar{gCase}\ \isavar{jPlus}\ \isavar{jInl}\ \isavar{jInr}\ \isavar{jCase}\ \isavar{jmInl}\ \isavar{jmInr}{\isacharsemicolon}{\kern0pt}\ \isaconst{gml{\isacharunderscore}{\kern0pt}jsig{\isachardot}{\kern0pt}gml{\isacharunderscore}{\kern0pt}Ty}\ \isavar{sS}\ \isavar{sMem}\ \isavar{W}\ \isavar{ent}\ \isavar{cT}\ \isavar{gU}\ \isavar{gBase}\ \isavar{{\isasymGamma}}\ \isavar{A}{\isacharsemicolon}{\kern0pt}\ \isaconst{gml{\isacharunderscore}{\kern0pt}jsig{\isachardot}{\kern0pt}gml{\isacharunderscore}{\kern0pt}ElEq}\ \isavar{sS}\ \isavar{sEq}\ \isavar{sMem}\ \isavar{W}\ \isavar{ent}\ \isavar{cT}\ \isavar{cO}\ \isavar{gU}\ \isavar{gBase}\ \isavar{{\isasymGamma}}\ \isavar{b}\ \isavar{b{\isacharprime}{\kern0pt}}\ \isavar{B}{\isasymrbrakk}\ {\isasymLongrightarrow}\ \isaconst{gml{\isacharunderscore}{\kern0pt}jsig{\isachardot}{\kern0pt}gml{\isacharunderscore}{\kern0pt}ElEq}\ \isavar{sS}\ \isavar{sEq}\ \isavar{sMem}\ \isavar{W}\ \isavar{ent}\ \isavar{cT}\ \isavar{cO}\ \isavar{gU}\ \isavar{gBase}\ \isavar{{\isasymGamma}}\ {\isacharparenleft}{\kern0pt}\isavar{jInr}\ \isavar{b}{\isacharparenright}{\kern0pt}\ {\isacharparenleft}{\kern0pt}\isavar{jInr}\ \isavar{b{\isacharprime}{\kern0pt}}{\isacharparenright}{\kern0pt}\ {\isacharparenleft}{\kern0pt}\isavar{jPlus}\ \isavar{A}\ \isavar{B}{\isacharparenright}{\kern0pt}\isasep\isanewline%
}%
\SNIP{Hybrids-Paper-Statements:thm:gml-s-pl-rules+1-7}{%
{\isasymlbrakk}\isaconst{gml{\isacharunderscore}{\kern0pt}jpl}\ \isavar{sS}\ \isavar{sEq}\ \isavar{sMem}\ \isavar{sAll}\ \isavar{W}\ \isavar{HS}\ \isavar{ent}\ \isavar{cT}\ \isavar{cO}\ \isavar{jsT}\ \isavar{jsO}\ \isavar{jV}\ \isavar{jlT}\ \isavar{jlO}\ \isavar{jiT}\ \isavar{jiO}\ \isavar{ji{\isadigit{2}}O}\ \isavar{gU}\ \isavar{gPlus}\ \isavar{gInl}\ \isavar{gInr}\ \isavar{gCase}\ \isavar{jPlus}\ \isavar{jInl}\ \isavar{jInr}\ \isavar{jCase}\ \isavar{jmInl}\ \isavar{jmInr}{\isacharsemicolon}{\kern0pt}\ \isaconst{gml{\isacharunderscore}{\kern0pt}jsig{\isachardot}{\kern0pt}gml{\isacharunderscore}{\kern0pt}Ty}\ \isavar{sS}\ \isavar{sMem}\ \isavar{W}\ \isavar{ent}\ \isavar{cT}\ \isavar{gU}\ \isavar{gBase}\ \isavar{{\isasymGamma}}\ \isavar{A}{\isacharsemicolon}{\kern0pt}\ \isaconst{gml{\isacharunderscore}{\kern0pt}jsig{\isachardot}{\kern0pt}gml{\isacharunderscore}{\kern0pt}Ty}\ \isavar{sS}\ \isavar{sMem}\ \isavar{W}\ \isavar{ent}\ \isavar{cT}\ \isavar{gU}\ \isavar{gBase}\ \isavar{{\isasymGamma}}\ \isavar{B}{\isacharsemicolon}{\kern0pt}\ \isaconst{gml{\isacharunderscore}{\kern0pt}jsig{\isachardot}{\kern0pt}gml{\isacharunderscore}{\kern0pt}Ty}\ \isavar{sS}\ \isavar{sMem}\ \isavar{W}\ \isavar{ent}\ \isavar{cT}\ \isavar{gU}\ \isavar{gBase}\ {\isacharparenleft}{\kern0pt}\isavar{jPlus}\ \isavar{A}\ \isavar{B}\ {\isacharhash}{\kern0pt}\ \isavar{{\isasymGamma}}{\isacharparenright}{\kern0pt}\ \isavar{C}{\isacharsemicolon}{\kern0pt}\ \isaconst{gml{\isacharunderscore}{\kern0pt}jsig{\isachardot}{\kern0pt}gml{\isacharunderscore}{\kern0pt}El}\ \isavar{sS}\ \isavar{sMem}\ \isavar{W}\ \isavar{ent}\ \isavar{cT}\ \isavar{cO}\ \isavar{gU}\ \isavar{gBase}\ {\isacharparenleft}{\kern0pt}\isavar{A}\ {\isacharhash}{\kern0pt}\ \isavar{{\isasymGamma}}{\isacharparenright}{\kern0pt}\ \isavar{d}\ {\isacharparenleft}{\kern0pt}\isavar{jmInl}\ \isavar{C}{\isacharparenright}{\kern0pt}{\isacharsemicolon}{\kern0pt}\ \isaconst{gml{\isacharunderscore}{\kern0pt}jsig{\isachardot}{\kern0pt}gml{\isacharunderscore}{\kern0pt}El}\ \isavar{sS}\ \isavar{sMem}\ \isavar{W}\ \isavar{ent}\ \isavar{cT}\ \isavar{cO}\ \isavar{gU}\ \isavar{gBase}\ {\isacharparenleft}{\kern0pt}\isavar{B}\ {\isacharhash}{\kern0pt}\ \isavar{{\isasymGamma}}{\isacharparenright}{\kern0pt}\ \isavar{e}\ {\isacharparenleft}{\kern0pt}\isavar{jmInr}\ \isavar{C}{\isacharparenright}{\kern0pt}{\isacharsemicolon}{\kern0pt}\ \isaconst{gml{\isacharunderscore}{\kern0pt}jsig{\isachardot}{\kern0pt}gml{\isacharunderscore}{\kern0pt}El}\ \isavar{sS}\ \isavar{sMem}\ \isavar{W}\ \isavar{ent}\ \isavar{cT}\ \isavar{cO}\ \isavar{gU}\ \isavar{gBase}\ \isavar{{\isasymGamma}}\ \isavar{c}\ {\isacharparenleft}{\kern0pt}\isavar{jPlus}\ \isavar{A}\ \isavar{B}{\isacharparenright}{\kern0pt}{\isasymrbrakk}\ {\isasymLongrightarrow}\ \isaconst{gml{\isacharunderscore}{\kern0pt}jsig{\isachardot}{\kern0pt}gml{\isacharunderscore}{\kern0pt}El}\ \isavar{sS}\ \isavar{sMem}\ \isavar{W}\ \isavar{ent}\ \isavar{cT}\ \isavar{cO}\ \isavar{gU}\ \isavar{gBase}\ \isavar{{\isasymGamma}}\ {\isacharparenleft}{\kern0pt}\isavar{jCase}\ \isavar{C}\ \isavar{d}\ \isavar{e}\ \isavar{c}{\isacharparenright}{\kern0pt}\ {\isacharparenleft}{\kern0pt}\isavar{jiT}\ \isavar{c}\ \isavar{C}{\isacharparenright}{\kern0pt}\isasep\isanewline%
}%
\SNIP{Hybrids-Paper-Statements:thm:gml-s-pl-rules+1-8}{%
{\isasymlbrakk}\isaconst{gml{\isacharunderscore}{\kern0pt}jpl}\ \isavar{sS}\ \isavar{sEq}\ \isavar{sMem}\ \isavar{sAll}\ \isavar{W}\ \isavar{HS}\ \isavar{ent}\ \isavar{cT}\ \isavar{cO}\ \isavar{jsT}\ \isavar{jsO}\ \isavar{jV}\ \isavar{jlT}\ \isavar{jlO}\ \isavar{jiT}\ \isavar{jiO}\ \isavar{ji{\isadigit{2}}O}\ \isavar{gU}\ \isavar{gPlus}\ \isavar{gInl}\ \isavar{gInr}\ \isavar{gCase}\ \isavar{jPlus}\ \isavar{jInl}\ \isavar{jInr}\ \isavar{jCase}\ \isavar{jmInl}\ \isavar{jmInr}{\isacharsemicolon}{\kern0pt}\ \isaconst{gml{\isacharunderscore}{\kern0pt}jsig{\isachardot}{\kern0pt}gml{\isacharunderscore}{\kern0pt}Ty}\ \isavar{sS}\ \isavar{sMem}\ \isavar{W}\ \isavar{ent}\ \isavar{cT}\ \isavar{gU}\ \isavar{gBase}\ \isavar{{\isasymGamma}}\ \isavar{A}{\isacharsemicolon}{\kern0pt}\ \isaconst{gml{\isacharunderscore}{\kern0pt}jsig{\isachardot}{\kern0pt}gml{\isacharunderscore}{\kern0pt}Ty}\ \isavar{sS}\ \isavar{sMem}\ \isavar{W}\ \isavar{ent}\ \isavar{cT}\ \isavar{gU}\ \isavar{gBase}\ \isavar{{\isasymGamma}}\ \isavar{B}{\isacharsemicolon}{\kern0pt}\ \isaconst{gml{\isacharunderscore}{\kern0pt}jsig{\isachardot}{\kern0pt}gml{\isacharunderscore}{\kern0pt}Ty}\ \isavar{sS}\ \isavar{sMem}\ \isavar{W}\ \isavar{ent}\ \isavar{cT}\ \isavar{gU}\ \isavar{gBase}\ {\isacharparenleft}{\kern0pt}\isavar{jPlus}\ \isavar{A}\ \isavar{B}\ {\isacharhash}{\kern0pt}\ \isavar{{\isasymGamma}}{\isacharparenright}{\kern0pt}\ \isavar{C}{\isacharsemicolon}{\kern0pt}\ \isaconst{gml{\isacharunderscore}{\kern0pt}jsig{\isachardot}{\kern0pt}gml{\isacharunderscore}{\kern0pt}TyEq}\ \isavar{sS}\ \isavar{sEq}\ \isavar{sMem}\ \isavar{W}\ \isavar{ent}\ \isavar{cT}\ \isavar{gU}\ \isavar{gBase}\ {\isacharparenleft}{\kern0pt}\isavar{jPlus}\ \isavar{A}\ \isavar{B}\ {\isacharhash}{\kern0pt}\ \isavar{{\isasymGamma}}{\isacharparenright}{\kern0pt}\ \isavar{C}\ \isavar{C{\isacharprime}{\kern0pt}}{\isacharsemicolon}{\kern0pt}\ \isaconst{gml{\isacharunderscore}{\kern0pt}jsig{\isachardot}{\kern0pt}gml{\isacharunderscore}{\kern0pt}ElEq}\ \isavar{sS}\ \isavar{sEq}\ \isavar{sMem}\ \isavar{W}\ \isavar{ent}\ \isavar{cT}\ \isavar{cO}\ \isavar{gU}\ \isavar{gBase}\ {\isacharparenleft}{\kern0pt}\isavar{A}\ {\isacharhash}{\kern0pt}\ \isavar{{\isasymGamma}}{\isacharparenright}{\kern0pt}\ \isavar{d}\ \isavar{d{\isacharprime}{\kern0pt}}\ {\isacharparenleft}{\kern0pt}\isavar{jmInl}\ \isavar{C}{\isacharparenright}{\kern0pt}{\isacharsemicolon}{\kern0pt}\ \isaconst{gml{\isacharunderscore}{\kern0pt}jsig{\isachardot}{\kern0pt}gml{\isacharunderscore}{\kern0pt}ElEq}\ \isavar{sS}\ \isavar{sEq}\ \isavar{sMem}\ \isavar{W}\ \isavar{ent}\ \isavar{cT}\ \isavar{cO}\ \isavar{gU}\ \isavar{gBase}\ {\isacharparenleft}{\kern0pt}\isavar{B}\ {\isacharhash}{\kern0pt}\ \isavar{{\isasymGamma}}{\isacharparenright}{\kern0pt}\ \isavar{e}\ \isavar{e{\isacharprime}{\kern0pt}}\ {\isacharparenleft}{\kern0pt}\isavar{jmInr}\ \isavar{C}{\isacharparenright}{\kern0pt}{\isacharsemicolon}{\kern0pt}\ \isaconst{gml{\isacharunderscore}{\kern0pt}jsig{\isachardot}{\kern0pt}gml{\isacharunderscore}{\kern0pt}ElEq}\ \isavar{sS}\ \isavar{sEq}\ \isavar{sMem}\ \isavar{W}\ \isavar{ent}\ \isavar{cT}\ \isavar{cO}\ \isavar{gU}\ \isavar{gBase}\ \isavar{{\isasymGamma}}\ \isavar{c}\ \isavar{c{\isacharprime}{\kern0pt}}\ {\isacharparenleft}{\kern0pt}\isavar{jPlus}\ \isavar{A}\ \isavar{B}{\isacharparenright}{\kern0pt}{\isasymrbrakk}\ {\isasymLongrightarrow}\ \isaconst{gml{\isacharunderscore}{\kern0pt}jsig{\isachardot}{\kern0pt}gml{\isacharunderscore}{\kern0pt}ElEq}\ \isavar{sS}\ \isavar{sEq}\ \isavar{sMem}\ \isavar{W}\ \isavar{ent}\ \isavar{cT}\ \isavar{cO}\ \isavar{gU}\ \isavar{gBase}\ \isavar{{\isasymGamma}}\ {\isacharparenleft}{\kern0pt}\isavar{jCase}\ \isavar{C}\ \isavar{d}\ \isavar{e}\ \isavar{c}{\isacharparenright}{\kern0pt}\ {\isacharparenleft}{\kern0pt}\isavar{jCase}\ \isavar{C{\isacharprime}{\kern0pt}}\ \isavar{d{\isacharprime}{\kern0pt}}\ \isavar{e{\isacharprime}{\kern0pt}}\ \isavar{c{\isacharprime}{\kern0pt}}{\isacharparenright}{\kern0pt}\ {\isacharparenleft}{\kern0pt}\isavar{jiT}\ \isavar{c}\ \isavar{C}{\isacharparenright}{\kern0pt}\isasep\isanewline%
}%
\SNIP{Hybrids-Paper-Statements:thm:gml-s-pl-rules+1-9}{%
{\isasymlbrakk}\isaconst{gml{\isacharunderscore}{\kern0pt}jpl}\ \isavar{sS}\ \isavar{sEq}\ \isavar{sMem}\ \isavar{sAll}\ \isavar{W}\ \isavar{HS}\ \isavar{ent}\ \isavar{cT}\ \isavar{cO}\ \isavar{jsT}\ \isavar{jsO}\ \isavar{jV}\ \isavar{jlT}\ \isavar{jlO}\ \isavar{jiT}\ \isavar{jiO}\ \isavar{ji{\isadigit{2}}O}\ \isavar{gU}\ \isavar{gPlus}\ \isavar{gInl}\ \isavar{gInr}\ \isavar{gCase}\ \isavar{jPlus}\ \isavar{jInl}\ \isavar{jInr}\ \isavar{jCase}\ \isavar{jmInl}\ \isavar{jmInr}{\isacharsemicolon}{\kern0pt}\ \isaconst{gml{\isacharunderscore}{\kern0pt}jsig{\isachardot}{\kern0pt}gml{\isacharunderscore}{\kern0pt}Ty}\ \isavar{sS}\ \isavar{sMem}\ \isavar{W}\ \isavar{ent}\ \isavar{cT}\ \isavar{gU}\ \isavar{gBase}\ \isavar{{\isasymGamma}}\ \isavar{A}{\isacharsemicolon}{\kern0pt}\ \isaconst{gml{\isacharunderscore}{\kern0pt}jsig{\isachardot}{\kern0pt}gml{\isacharunderscore}{\kern0pt}Ty}\ \isavar{sS}\ \isavar{sMem}\ \isavar{W}\ \isavar{ent}\ \isavar{cT}\ \isavar{gU}\ \isavar{gBase}\ \isavar{{\isasymGamma}}\ \isavar{B}{\isacharsemicolon}{\kern0pt}\ \isaconst{gml{\isacharunderscore}{\kern0pt}jsig{\isachardot}{\kern0pt}gml{\isacharunderscore}{\kern0pt}Ty}\ \isavar{sS}\ \isavar{sMem}\ \isavar{W}\ \isavar{ent}\ \isavar{cT}\ \isavar{gU}\ \isavar{gBase}\ {\isacharparenleft}{\kern0pt}\isavar{jPlus}\ \isavar{A}\ \isavar{B}\ {\isacharhash}{\kern0pt}\ \isavar{{\isasymGamma}}{\isacharparenright}{\kern0pt}\ \isavar{C}{\isacharsemicolon}{\kern0pt}\ \isaconst{gml{\isacharunderscore}{\kern0pt}jsig{\isachardot}{\kern0pt}gml{\isacharunderscore}{\kern0pt}El}\ \isavar{sS}\ \isavar{sMem}\ \isavar{W}\ \isavar{ent}\ \isavar{cT}\ \isavar{cO}\ \isavar{gU}\ \isavar{gBase}\ {\isacharparenleft}{\kern0pt}\isavar{A}\ {\isacharhash}{\kern0pt}\ \isavar{{\isasymGamma}}{\isacharparenright}{\kern0pt}\ \isavar{d}\ {\isacharparenleft}{\kern0pt}\isavar{jmInl}\ \isavar{C}{\isacharparenright}{\kern0pt}{\isacharsemicolon}{\kern0pt}\ \isaconst{gml{\isacharunderscore}{\kern0pt}jsig{\isachardot}{\kern0pt}gml{\isacharunderscore}{\kern0pt}El}\ \isavar{sS}\ \isavar{sMem}\ \isavar{W}\ \isavar{ent}\ \isavar{cT}\ \isavar{cO}\ \isavar{gU}\ \isavar{gBase}\ {\isacharparenleft}{\kern0pt}\isavar{B}\ {\isacharhash}{\kern0pt}\ \isavar{{\isasymGamma}}{\isacharparenright}{\kern0pt}\ \isavar{e}\ {\isacharparenleft}{\kern0pt}\isavar{jmInr}\ \isavar{C}{\isacharparenright}{\kern0pt}{\isacharsemicolon}{\kern0pt}\ \isaconst{gml{\isacharunderscore}{\kern0pt}jsig{\isachardot}{\kern0pt}gml{\isacharunderscore}{\kern0pt}El}\ \isavar{sS}\ \isavar{sMem}\ \isavar{W}\ \isavar{ent}\ \isavar{cT}\ \isavar{cO}\ \isavar{gU}\ \isavar{gBase}\ \isavar{{\isasymGamma}}\ \isavar{a}\ \isavar{A}{\isasymrbrakk}\ {\isasymLongrightarrow}\ \isaconst{gml{\isacharunderscore}{\kern0pt}jsig{\isachardot}{\kern0pt}gml{\isacharunderscore}{\kern0pt}ElEq}\ \isavar{sS}\ \isavar{sEq}\ \isavar{sMem}\ \isavar{W}\ \isavar{ent}\ \isavar{cT}\ \isavar{cO}\ \isavar{gU}\ \isavar{gBase}\ \isavar{{\isasymGamma}}\ {\isacharparenleft}{\kern0pt}\isavar{jCase}\ \isavar{C}\ \isavar{d}\ \isavar{e}\ {\isacharparenleft}{\kern0pt}\isavar{jInl}\ \isavar{a}{\isacharparenright}{\kern0pt}{\isacharparenright}{\kern0pt}\ {\isacharparenleft}{\kern0pt}\isavar{jiO}\ \isavar{a}\ \isavar{d}{\isacharparenright}{\kern0pt}\ {\isacharparenleft}{\kern0pt}\isavar{jiT}\ {\isacharparenleft}{\kern0pt}\isavar{jInl}\ \isavar{a}{\isacharparenright}{\kern0pt}\ \isavar{C}{\isacharparenright}{\kern0pt}\isasep\isanewline%
}%
\SNIP{Hybrids-Paper-Statements:thm:gml-s-pl-rules+1-10}{%
{\isasymlbrakk}\isaconst{gml{\isacharunderscore}{\kern0pt}jpl}\ \isavar{sS}\ \isavar{sEq}\ \isavar{sMem}\ \isavar{sAll}\ \isavar{W}\ \isavar{HS}\ \isavar{ent}\ \isavar{cT}\ \isavar{cO}\ \isavar{jsT}\ \isavar{jsO}\ \isavar{jV}\ \isavar{jlT}\ \isavar{jlO}\ \isavar{jiT}\ \isavar{jiO}\ \isavar{ji{\isadigit{2}}O}\ \isavar{gU}\ \isavar{gPlus}\ \isavar{gInl}\ \isavar{gInr}\ \isavar{gCase}\ \isavar{jPlus}\ \isavar{jInl}\ \isavar{jInr}\ \isavar{jCase}\ \isavar{jmInl}\ \isavar{jmInr}{\isacharsemicolon}{\kern0pt}\ \isaconst{gml{\isacharunderscore}{\kern0pt}jsig{\isachardot}{\kern0pt}gml{\isacharunderscore}{\kern0pt}Ty}\ \isavar{sS}\ \isavar{sMem}\ \isavar{W}\ \isavar{ent}\ \isavar{cT}\ \isavar{gU}\ \isavar{gBase}\ \isavar{{\isasymGamma}}\ \isavar{A}{\isacharsemicolon}{\kern0pt}\ \isaconst{gml{\isacharunderscore}{\kern0pt}jsig{\isachardot}{\kern0pt}gml{\isacharunderscore}{\kern0pt}Ty}\ \isavar{sS}\ \isavar{sMem}\ \isavar{W}\ \isavar{ent}\ \isavar{cT}\ \isavar{gU}\ \isavar{gBase}\ \isavar{{\isasymGamma}}\ \isavar{B}{\isacharsemicolon}{\kern0pt}\ \isaconst{gml{\isacharunderscore}{\kern0pt}jsig{\isachardot}{\kern0pt}gml{\isacharunderscore}{\kern0pt}Ty}\ \isavar{sS}\ \isavar{sMem}\ \isavar{W}\ \isavar{ent}\ \isavar{cT}\ \isavar{gU}\ \isavar{gBase}\ {\isacharparenleft}{\kern0pt}\isavar{jPlus}\ \isavar{A}\ \isavar{B}\ {\isacharhash}{\kern0pt}\ \isavar{{\isasymGamma}}{\isacharparenright}{\kern0pt}\ \isavar{C}{\isacharsemicolon}{\kern0pt}\ \isaconst{gml{\isacharunderscore}{\kern0pt}jsig{\isachardot}{\kern0pt}gml{\isacharunderscore}{\kern0pt}El}\ \isavar{sS}\ \isavar{sMem}\ \isavar{W}\ \isavar{ent}\ \isavar{cT}\ \isavar{cO}\ \isavar{gU}\ \isavar{gBase}\ {\isacharparenleft}{\kern0pt}\isavar{A}\ {\isacharhash}{\kern0pt}\ \isavar{{\isasymGamma}}{\isacharparenright}{\kern0pt}\ \isavar{d}\ {\isacharparenleft}{\kern0pt}\isavar{jmInl}\ \isavar{C}{\isacharparenright}{\kern0pt}{\isacharsemicolon}{\kern0pt}\ \isaconst{gml{\isacharunderscore}{\kern0pt}jsig{\isachardot}{\kern0pt}gml{\isacharunderscore}{\kern0pt}El}\ \isavar{sS}\ \isavar{sMem}\ \isavar{W}\ \isavar{ent}\ \isavar{cT}\ \isavar{cO}\ \isavar{gU}\ \isavar{gBase}\ {\isacharparenleft}{\kern0pt}\isavar{B}\ {\isacharhash}{\kern0pt}\ \isavar{{\isasymGamma}}{\isacharparenright}{\kern0pt}\ \isavar{e}\ {\isacharparenleft}{\kern0pt}\isavar{jmInr}\ \isavar{C}{\isacharparenright}{\kern0pt}{\isacharsemicolon}{\kern0pt}\ \isaconst{gml{\isacharunderscore}{\kern0pt}jsig{\isachardot}{\kern0pt}gml{\isacharunderscore}{\kern0pt}El}\ \isavar{sS}\ \isavar{sMem}\ \isavar{W}\ \isavar{ent}\ \isavar{cT}\ \isavar{cO}\ \isavar{gU}\ \isavar{gBase}\ \isavar{{\isasymGamma}}\ \isavar{b}\ \isavar{B}{\isasymrbrakk}\ {\isasymLongrightarrow}\ \isaconst{gml{\isacharunderscore}{\kern0pt}jsig{\isachardot}{\kern0pt}gml{\isacharunderscore}{\kern0pt}ElEq}\ \isavar{sS}\ \isavar{sEq}\ \isavar{sMem}\ \isavar{W}\ \isavar{ent}\ \isavar{cT}\ \isavar{cO}\ \isavar{gU}\ \isavar{gBase}\ \isavar{{\isasymGamma}}\ {\isacharparenleft}{\kern0pt}\isavar{jCase}\ \isavar{C}\ \isavar{d}\ \isavar{e}\ {\isacharparenleft}{\kern0pt}\isavar{jInr}\ \isavar{b}{\isacharparenright}{\kern0pt}{\isacharparenright}{\kern0pt}\ {\isacharparenleft}{\kern0pt}\isavar{jiO}\ \isavar{b}\ \isavar{e}{\isacharparenright}{\kern0pt}\ {\isacharparenleft}{\kern0pt}\isavar{jiT}\ {\isacharparenleft}{\kern0pt}\isavar{jInr}\ \isavar{b}{\isacharparenright}{\kern0pt}\ \isavar{C}{\isacharparenright}{\kern0pt}}%
}%
\SNIP{Hybrids-Paper-Statements:context:gml-jsg+1-0}{%
\isakeywordONE{context}\isamarkupfalse%
\ gml{\isacharunderscore}{\kern0pt}jsg%
}%
\SNIP{Hybrids-Paper-Statements:thm:gml-s-sg-rules+1-0}{%
\isakeywordONE{thm}\isamarkupfalse%
\ gml{\isacharunderscore}{\kern0pt}s{\isacharunderscore}{\kern0pt}sg{\isacharunderscore}{\kern0pt}rules%
\isanewline%
}%
\SNIP{Hybrids-Paper-Statements:thm:gml-s-sg-rules+1-1}{%
\isa{{\isasymlbrakk}\isaconst{gml{\isacharunderscore}{\kern0pt}jsg}\ \isavar{sS}\ \isavar{sEq}\ \isavar{sMem}\ \isavar{sAll}\ \isavar{W}\ \isavar{HS}\ \isavar{ent}\ \isavar{cT}\ \isavar{cO}\ \isavar{jsT}\ \isavar{jsO}\ \isavar{jV}\ \isavar{jlT}\ \isavar{jlO}\ \isavar{jiT}\ \isavar{jiO}\ \isavar{ji{\isadigit{2}}O}\ \isavar{gU}\ \isavar{gSig}\ \isavar{gPair}\ \isavar{gSpl}\ \isavar{jSig}\ \isavar{jPair}\ \isavar{jSpl}\ \isavar{jmPair}{\isacharsemicolon}{\kern0pt}\ \isaconst{gml{\isacharunderscore}{\kern0pt}jsig{\isachardot}{\kern0pt}gml{\isacharunderscore}{\kern0pt}Ty}\ \isavar{sS}\ \isavar{sMem}\ \isavar{W}\ \isavar{ent}\ \isavar{cT}\ \isavar{gU}\ \isavar{gBase}\ \isavar{{\isasymGamma}}\ \isavar{A}{\isacharsemicolon}{\kern0pt}\ \isaconst{gml{\isacharunderscore}{\kern0pt}jsig{\isachardot}{\kern0pt}gml{\isacharunderscore}{\kern0pt}Ty}\ \isavar{sS}\ \isavar{sMem}\ \isavar{W}\ \isavar{ent}\ \isavar{cT}\ \isavar{gU}\ \isavar{gBase}\ {\isacharparenleft}{\kern0pt}\isavar{A}\ {\isacharhash}{\kern0pt}\ \isavar{{\isasymGamma}}{\isacharparenright}{\kern0pt}\ \isavar{B}{\isasymrbrakk}\ {\isasymLongrightarrow}\ \isaconst{gml{\isacharunderscore}{\kern0pt}jsig{\isachardot}{\kern0pt}gml{\isacharunderscore}{\kern0pt}Ty}\ \isavar{sS}\ \isavar{sMem}\ \isavar{W}\ \isavar{ent}\ \isavar{cT}\ \isavar{gU}\ \isavar{gBase}\ \isavar{{\isasymGamma}}\ {\isacharparenleft}{\kern0pt}\isavar{jSig}\ \isavar{A}\ \isavar{B}{\isacharparenright}{\kern0pt}\isasep\isanewline%
}%
\SNIP{Hybrids-Paper-Statements:thm:gml-s-sg-rules+1-2}{%
{\isasymlbrakk}\isaconst{gml{\isacharunderscore}{\kern0pt}jsg}\ \isavar{sS}\ \isavar{sEq}\ \isavar{sMem}\ \isavar{sAll}\ \isavar{W}\ \isavar{HS}\ \isavar{ent}\ \isavar{cT}\ \isavar{cO}\ \isavar{jsT}\ \isavar{jsO}\ \isavar{jV}\ \isavar{jlT}\ \isavar{jlO}\ \isavar{jiT}\ \isavar{jiO}\ \isavar{ji{\isadigit{2}}O}\ \isavar{gU}\ \isavar{gSig}\ \isavar{gPair}\ \isavar{gSpl}\ \isavar{jSig}\ \isavar{jPair}\ \isavar{jSpl}\ \isavar{jmPair}{\isacharsemicolon}{\kern0pt}\ \isaconst{gml{\isacharunderscore}{\kern0pt}jsig{\isachardot}{\kern0pt}gml{\isacharunderscore}{\kern0pt}TyEq}\ \isavar{sS}\ \isavar{sEq}\ \isavar{sMem}\ \isavar{W}\ \isavar{ent}\ \isavar{cT}\ \isavar{gU}\ \isavar{gBase}\ \isavar{{\isasymGamma}}\ \isavar{A}\ \isavar{A{\isacharprime}{\kern0pt}}{\isacharsemicolon}{\kern0pt}\ \isaconst{gml{\isacharunderscore}{\kern0pt}jsig{\isachardot}{\kern0pt}gml{\isacharunderscore}{\kern0pt}TyEq}\ \isavar{sS}\ \isavar{sEq}\ \isavar{sMem}\ \isavar{W}\ \isavar{ent}\ \isavar{cT}\ \isavar{gU}\ \isavar{gBase}\ {\isacharparenleft}{\kern0pt}\isavar{A}\ {\isacharhash}{\kern0pt}\ \isavar{{\isasymGamma}}{\isacharparenright}{\kern0pt}\ \isavar{B}\ \isavar{B{\isacharprime}{\kern0pt}}{\isasymrbrakk}\ {\isasymLongrightarrow}\ \isaconst{gml{\isacharunderscore}{\kern0pt}jsig{\isachardot}{\kern0pt}gml{\isacharunderscore}{\kern0pt}TyEq}\ \isavar{sS}\ \isavar{sEq}\ \isavar{sMem}\ \isavar{W}\ \isavar{ent}\ \isavar{cT}\ \isavar{gU}\ \isavar{gBase}\ \isavar{{\isasymGamma}}\ {\isacharparenleft}{\kern0pt}\isavar{jSig}\ \isavar{A}\ \isavar{B}{\isacharparenright}{\kern0pt}\ {\isacharparenleft}{\kern0pt}\isavar{jSig}\ \isavar{A{\isacharprime}{\kern0pt}}\ \isavar{B{\isacharprime}{\kern0pt}}{\isacharparenright}{\kern0pt}\isasep\isanewline%
}%
\SNIP{Hybrids-Paper-Statements:thm:gml-s-sg-rules+1-3}{%
{\isasymlbrakk}\isaconst{gml{\isacharunderscore}{\kern0pt}jsg}\ \isavar{sS}\ \isavar{sEq}\ \isavar{sMem}\ \isavar{sAll}\ \isavar{W}\ \isavar{HS}\ \isavar{ent}\ \isavar{cT}\ \isavar{cO}\ \isavar{jsT}\ \isavar{jsO}\ \isavar{jV}\ \isavar{jlT}\ \isavar{jlO}\ \isavar{jiT}\ \isavar{jiO}\ \isavar{ji{\isadigit{2}}O}\ \isavar{gU}\ \isavar{gSig}\ \isavar{gPair}\ \isavar{gSpl}\ \isavar{jSig}\ \isavar{jPair}\ \isavar{jSpl}\ \isavar{jmPair}{\isacharsemicolon}{\kern0pt}\ \isaconst{gml{\isacharunderscore}{\kern0pt}jsig{\isachardot}{\kern0pt}gml{\isacharunderscore}{\kern0pt}Ty}\ \isavar{sS}\ \isavar{sMem}\ \isavar{W}\ \isavar{ent}\ \isavar{cT}\ \isavar{gU}\ \isavar{gBase}\ {\isacharparenleft}{\kern0pt}\isavar{A}\ {\isacharhash}{\kern0pt}\ \isavar{{\isasymGamma}}{\isacharparenright}{\kern0pt}\ \isavar{B}{\isacharsemicolon}{\kern0pt}\ \isaconst{gml{\isacharunderscore}{\kern0pt}jsig{\isachardot}{\kern0pt}gml{\isacharunderscore}{\kern0pt}El}\ \isavar{sS}\ \isavar{sMem}\ \isavar{W}\ \isavar{ent}\ \isavar{cT}\ \isavar{cO}\ \isavar{gU}\ \isavar{gBase}\ \isavar{{\isasymGamma}}\ \isavar{a}\ \isavar{A}{\isacharsemicolon}{\kern0pt}\ \isaconst{gml{\isacharunderscore}{\kern0pt}jsig{\isachardot}{\kern0pt}gml{\isacharunderscore}{\kern0pt}El}\ \isavar{sS}\ \isavar{sMem}\ \isavar{W}\ \isavar{ent}\ \isavar{cT}\ \isavar{cO}\ \isavar{gU}\ \isavar{gBase}\ \isavar{{\isasymGamma}}\ \isavar{b}\ {\isacharparenleft}{\kern0pt}\isavar{jiT}\ \isavar{a}\ \isavar{B}{\isacharparenright}{\kern0pt}{\isasymrbrakk}\ {\isasymLongrightarrow}\ \isaconst{gml{\isacharunderscore}{\kern0pt}jsig{\isachardot}{\kern0pt}gml{\isacharunderscore}{\kern0pt}El}\ \isavar{sS}\ \isavar{sMem}\ \isavar{W}\ \isavar{ent}\ \isavar{cT}\ \isavar{cO}\ \isavar{gU}\ \isavar{gBase}\ \isavar{{\isasymGamma}}\ {\isacharparenleft}{\kern0pt}\isavar{jPair}\ \isavar{a}\ \isavar{b}{\isacharparenright}{\kern0pt}\ {\isacharparenleft}{\kern0pt}\isavar{jSig}\ \isavar{A}\ \isavar{B}{\isacharparenright}{\kern0pt}\isasep\isanewline%
}%
\SNIP{Hybrids-Paper-Statements:thm:gml-s-sg-rules+1-4}{%
{\isasymlbrakk}\isaconst{gml{\isacharunderscore}{\kern0pt}jsg}\ \isavar{sS}\ \isavar{sEq}\ \isavar{sMem}\ \isavar{sAll}\ \isavar{W}\ \isavar{HS}\ \isavar{ent}\ \isavar{cT}\ \isavar{cO}\ \isavar{jsT}\ \isavar{jsO}\ \isavar{jV}\ \isavar{jlT}\ \isavar{jlO}\ \isavar{jiT}\ \isavar{jiO}\ \isavar{ji{\isadigit{2}}O}\ \isavar{gU}\ \isavar{gSig}\ \isavar{gPair}\ \isavar{gSpl}\ \isavar{jSig}\ \isavar{jPair}\ \isavar{jSpl}\ \isavar{jmPair}{\isacharsemicolon}{\kern0pt}\ \isaconst{gml{\isacharunderscore}{\kern0pt}jsig{\isachardot}{\kern0pt}gml{\isacharunderscore}{\kern0pt}Ty}\ \isavar{sS}\ \isavar{sMem}\ \isavar{W}\ \isavar{ent}\ \isavar{cT}\ \isavar{gU}\ \isavar{gBase}\ {\isacharparenleft}{\kern0pt}\isavar{A}\ {\isacharhash}{\kern0pt}\ \isavar{{\isasymGamma}}{\isacharparenright}{\kern0pt}\ \isavar{B}{\isacharsemicolon}{\kern0pt}\ \isaconst{gml{\isacharunderscore}{\kern0pt}jsig{\isachardot}{\kern0pt}gml{\isacharunderscore}{\kern0pt}ElEq}\ \isavar{sS}\ \isavar{sEq}\ \isavar{sMem}\ \isavar{W}\ \isavar{ent}\ \isavar{cT}\ \isavar{cO}\ \isavar{gU}\ \isavar{gBase}\ \isavar{{\isasymGamma}}\ \isavar{a}\ \isavar{a{\isacharprime}{\kern0pt}}\ \isavar{A}{\isacharsemicolon}{\kern0pt}\ \isaconst{gml{\isacharunderscore}{\kern0pt}jsig{\isachardot}{\kern0pt}gml{\isacharunderscore}{\kern0pt}ElEq}\ \isavar{sS}\ \isavar{sEq}\ \isavar{sMem}\ \isavar{W}\ \isavar{ent}\ \isavar{cT}\ \isavar{cO}\ \isavar{gU}\ \isavar{gBase}\ \isavar{{\isasymGamma}}\ \isavar{b}\ \isavar{b{\isacharprime}{\kern0pt}}\ {\isacharparenleft}{\kern0pt}\isavar{jiT}\ \isavar{a}\ \isavar{B}{\isacharparenright}{\kern0pt}{\isasymrbrakk}\ {\isasymLongrightarrow}\ \isaconst{gml{\isacharunderscore}{\kern0pt}jsig{\isachardot}{\kern0pt}gml{\isacharunderscore}{\kern0pt}ElEq}\ \isavar{sS}\ \isavar{sEq}\ \isavar{sMem}\ \isavar{W}\ \isavar{ent}\ \isavar{cT}\ \isavar{cO}\ \isavar{gU}\ \isavar{gBase}\ \isavar{{\isasymGamma}}\ {\isacharparenleft}{\kern0pt}\isavar{jPair}\ \isavar{a}\ \isavar{b}{\isacharparenright}{\kern0pt}\ {\isacharparenleft}{\kern0pt}\isavar{jPair}\ \isavar{a{\isacharprime}{\kern0pt}}\ \isavar{b{\isacharprime}{\kern0pt}}{\isacharparenright}{\kern0pt}\ {\isacharparenleft}{\kern0pt}\isavar{jSig}\ \isavar{A}\ \isavar{B}{\isacharparenright}{\kern0pt}\isasep\isanewline%
}%
\SNIP{Hybrids-Paper-Statements:thm:gml-s-sg-rules+1-5}{%
{\isasymlbrakk}\isaconst{gml{\isacharunderscore}{\kern0pt}jsg}\ \isavar{sS}\ \isavar{sEq}\ \isavar{sMem}\ \isavar{sAll}\ \isavar{W}\ \isavar{HS}\ \isavar{ent}\ \isavar{cT}\ \isavar{cO}\ \isavar{jsT}\ \isavar{jsO}\ \isavar{jV}\ \isavar{jlT}\ \isavar{jlO}\ \isavar{jiT}\ \isavar{jiO}\ \isavar{ji{\isadigit{2}}O}\ \isavar{gU}\ \isavar{gSig}\ \isavar{gPair}\ \isavar{gSpl}\ \isavar{jSig}\ \isavar{jPair}\ \isavar{jSpl}\ \isavar{jmPair}{\isacharsemicolon}{\kern0pt}\ \isaconst{gml{\isacharunderscore}{\kern0pt}jsig{\isachardot}{\kern0pt}gml{\isacharunderscore}{\kern0pt}Ty}\ \isavar{sS}\ \isavar{sMem}\ \isavar{W}\ \isavar{ent}\ \isavar{cT}\ \isavar{gU}\ \isavar{gBase}\ \isavar{{\isasymGamma}}\ \isavar{A}{\isacharsemicolon}{\kern0pt}\ \isaconst{gml{\isacharunderscore}{\kern0pt}jsig{\isachardot}{\kern0pt}gml{\isacharunderscore}{\kern0pt}Ty}\ \isavar{sS}\ \isavar{sMem}\ \isavar{W}\ \isavar{ent}\ \isavar{cT}\ \isavar{gU}\ \isavar{gBase}\ {\isacharparenleft}{\kern0pt}\isavar{A}\ {\isacharhash}{\kern0pt}\ \isavar{{\isasymGamma}}{\isacharparenright}{\kern0pt}\ \isavar{B}{\isacharsemicolon}{\kern0pt}\ \isaconst{gml{\isacharunderscore}{\kern0pt}jsig{\isachardot}{\kern0pt}gml{\isacharunderscore}{\kern0pt}Ty}\ \isavar{sS}\ \isavar{sMem}\ \isavar{W}\ \isavar{ent}\ \isavar{cT}\ \isavar{gU}\ \isavar{gBase}\ {\isacharparenleft}{\kern0pt}\isavar{jSig}\ \isavar{A}\ \isavar{B}\ {\isacharhash}{\kern0pt}\ \isavar{{\isasymGamma}}{\isacharparenright}{\kern0pt}\ \isavar{C}{\isacharsemicolon}{\kern0pt}\ \isaconst{gml{\isacharunderscore}{\kern0pt}jsig{\isachardot}{\kern0pt}gml{\isacharunderscore}{\kern0pt}El}\ \isavar{sS}\ \isavar{sMem}\ \isavar{W}\ \isavar{ent}\ \isavar{cT}\ \isavar{cO}\ \isavar{gU}\ \isavar{gBase}\ {\isacharparenleft}{\kern0pt}\isavar{B}\ {\isacharhash}{\kern0pt}\ \isavar{A}\ {\isacharhash}{\kern0pt}\ \isavar{{\isasymGamma}}{\isacharparenright}{\kern0pt}\ \isavar{d}\ {\isacharparenleft}{\kern0pt}\isavar{jmPair}\ \isavar{C}{\isacharparenright}{\kern0pt}{\isacharsemicolon}{\kern0pt}\ \isaconst{gml{\isacharunderscore}{\kern0pt}jsig{\isachardot}{\kern0pt}gml{\isacharunderscore}{\kern0pt}El}\ \isavar{sS}\ \isavar{sMem}\ \isavar{W}\ \isavar{ent}\ \isavar{cT}\ \isavar{cO}\ \isavar{gU}\ \isavar{gBase}\ \isavar{{\isasymGamma}}\ \isavar{c}\ {\isacharparenleft}{\kern0pt}\isavar{jSig}\ \isavar{A}\ \isavar{B}{\isacharparenright}{\kern0pt}{\isasymrbrakk}\ {\isasymLongrightarrow}\ \isaconst{gml{\isacharunderscore}{\kern0pt}jsig{\isachardot}{\kern0pt}gml{\isacharunderscore}{\kern0pt}El}\ \isavar{sS}\ \isavar{sMem}\ \isavar{W}\ \isavar{ent}\ \isavar{cT}\ \isavar{cO}\ \isavar{gU}\ \isavar{gBase}\ \isavar{{\isasymGamma}}\ {\isacharparenleft}{\kern0pt}\isavar{jSpl}\ \isavar{C}\ \isavar{d}\ \isavar{c}{\isacharparenright}{\kern0pt}\ {\isacharparenleft}{\kern0pt}\isavar{jiT}\ \isavar{c}\ \isavar{C}{\isacharparenright}{\kern0pt}\isasep\isanewline%
}%
\SNIP{Hybrids-Paper-Statements:thm:gml-s-sg-rules+1-6}{%
{\isasymlbrakk}\isaconst{gml{\isacharunderscore}{\kern0pt}jsg}\ \isavar{sS}\ \isavar{sEq}\ \isavar{sMem}\ \isavar{sAll}\ \isavar{W}\ \isavar{HS}\ \isavar{ent}\ \isavar{cT}\ \isavar{cO}\ \isavar{jsT}\ \isavar{jsO}\ \isavar{jV}\ \isavar{jlT}\ \isavar{jlO}\ \isavar{jiT}\ \isavar{jiO}\ \isavar{ji{\isadigit{2}}O}\ \isavar{gU}\ \isavar{gSig}\ \isavar{gPair}\ \isavar{gSpl}\ \isavar{jSig}\ \isavar{jPair}\ \isavar{jSpl}\ \isavar{jmPair}{\isacharsemicolon}{\kern0pt}\ \isaconst{gml{\isacharunderscore}{\kern0pt}jsig{\isachardot}{\kern0pt}gml{\isacharunderscore}{\kern0pt}Ty}\ \isavar{sS}\ \isavar{sMem}\ \isavar{W}\ \isavar{ent}\ \isavar{cT}\ \isavar{gU}\ \isavar{gBase}\ \isavar{{\isasymGamma}}\ \isavar{A}{\isacharsemicolon}{\kern0pt}\ \isaconst{gml{\isacharunderscore}{\kern0pt}jsig{\isachardot}{\kern0pt}gml{\isacharunderscore}{\kern0pt}Ty}\ \isavar{sS}\ \isavar{sMem}\ \isavar{W}\ \isavar{ent}\ \isavar{cT}\ \isavar{gU}\ \isavar{gBase}\ {\isacharparenleft}{\kern0pt}\isavar{A}\ {\isacharhash}{\kern0pt}\ \isavar{{\isasymGamma}}{\isacharparenright}{\kern0pt}\ \isavar{B}{\isacharsemicolon}{\kern0pt}\ \isaconst{gml{\isacharunderscore}{\kern0pt}jsig{\isachardot}{\kern0pt}gml{\isacharunderscore}{\kern0pt}Ty}\ \isavar{sS}\ \isavar{sMem}\ \isavar{W}\ \isavar{ent}\ \isavar{cT}\ \isavar{gU}\ \isavar{gBase}\ {\isacharparenleft}{\kern0pt}\isavar{jSig}\ \isavar{A}\ \isavar{B}\ {\isacharhash}{\kern0pt}\ \isavar{{\isasymGamma}}{\isacharparenright}{\kern0pt}\ \isavar{C}{\isacharsemicolon}{\kern0pt}\ \isaconst{gml{\isacharunderscore}{\kern0pt}jsig{\isachardot}{\kern0pt}gml{\isacharunderscore}{\kern0pt}TyEq}\ \isavar{sS}\ \isavar{sEq}\ \isavar{sMem}\ \isavar{W}\ \isavar{ent}\ \isavar{cT}\ \isavar{gU}\ \isavar{gBase}\ {\isacharparenleft}{\kern0pt}\isavar{jSig}\ \isavar{A}\ \isavar{B}\ {\isacharhash}{\kern0pt}\ \isavar{{\isasymGamma}}{\isacharparenright}{\kern0pt}\ \isavar{C}\ \isavar{C{\isacharprime}{\kern0pt}}{\isacharsemicolon}{\kern0pt}\ \isaconst{gml{\isacharunderscore}{\kern0pt}jsig{\isachardot}{\kern0pt}gml{\isacharunderscore}{\kern0pt}ElEq}\ \isavar{sS}\ \isavar{sEq}\ \isavar{sMem}\ \isavar{W}\ \isavar{ent}\ \isavar{cT}\ \isavar{cO}\ \isavar{gU}\ \isavar{gBase}\ {\isacharparenleft}{\kern0pt}\isavar{B}\ {\isacharhash}{\kern0pt}\ \isavar{A}\ {\isacharhash}{\kern0pt}\ \isavar{{\isasymGamma}}{\isacharparenright}{\kern0pt}\ \isavar{d}\ \isavar{d{\isacharprime}{\kern0pt}}\ {\isacharparenleft}{\kern0pt}\isavar{jmPair}\ \isavar{C}{\isacharparenright}{\kern0pt}{\isacharsemicolon}{\kern0pt}\ \isaconst{gml{\isacharunderscore}{\kern0pt}jsig{\isachardot}{\kern0pt}gml{\isacharunderscore}{\kern0pt}ElEq}\ \isavar{sS}\ \isavar{sEq}\ \isavar{sMem}\ \isavar{W}\ \isavar{ent}\ \isavar{cT}\ \isavar{cO}\ \isavar{gU}\ \isavar{gBase}\ \isavar{{\isasymGamma}}\ \isavar{c}\ \isavar{c{\isacharprime}{\kern0pt}}\ {\isacharparenleft}{\kern0pt}\isavar{jSig}\ \isavar{A}\ \isavar{B}{\isacharparenright}{\kern0pt}{\isasymrbrakk}\ {\isasymLongrightarrow}\ \isaconst{gml{\isacharunderscore}{\kern0pt}jsig{\isachardot}{\kern0pt}gml{\isacharunderscore}{\kern0pt}ElEq}\ \isavar{sS}\ \isavar{sEq}\ \isavar{sMem}\ \isavar{W}\ \isavar{ent}\ \isavar{cT}\ \isavar{cO}\ \isavar{gU}\ \isavar{gBase}\ \isavar{{\isasymGamma}}\ {\isacharparenleft}{\kern0pt}\isavar{jSpl}\ \isavar{C}\ \isavar{d}\ \isavar{c}{\isacharparenright}{\kern0pt}\ {\isacharparenleft}{\kern0pt}\isavar{jSpl}\ \isavar{C{\isacharprime}{\kern0pt}}\ \isavar{d{\isacharprime}{\kern0pt}}\ \isavar{c{\isacharprime}{\kern0pt}}{\isacharparenright}{\kern0pt}\ {\isacharparenleft}{\kern0pt}\isavar{jiT}\ \isavar{c}\ \isavar{C}{\isacharparenright}{\kern0pt}\isasep\isanewline%
}%
\SNIP{Hybrids-Paper-Statements:thm:gml-s-sg-rules+1-7}{%
{\isasymlbrakk}\isaconst{gml{\isacharunderscore}{\kern0pt}jsg}\ \isavar{sS}\ \isavar{sEq}\ \isavar{sMem}\ \isavar{sAll}\ \isavar{W}\ \isavar{HS}\ \isavar{ent}\ \isavar{cT}\ \isavar{cO}\ \isavar{jsT}\ \isavar{jsO}\ \isavar{jV}\ \isavar{jlT}\ \isavar{jlO}\ \isavar{jiT}\ \isavar{jiO}\ \isavar{ji{\isadigit{2}}O}\ \isavar{gU}\ \isavar{gSig}\ \isavar{gPair}\ \isavar{gSpl}\ \isavar{jSig}\ \isavar{jPair}\ \isavar{jSpl}\ \isavar{jmPair}{\isacharsemicolon}{\kern0pt}\ \isaconst{gml{\isacharunderscore}{\kern0pt}jsig{\isachardot}{\kern0pt}gml{\isacharunderscore}{\kern0pt}Ty}\ \isavar{sS}\ \isavar{sMem}\ \isavar{W}\ \isavar{ent}\ \isavar{cT}\ \isavar{gU}\ \isavar{gBase}\ \isavar{{\isasymGamma}}\ \isavar{A}{\isacharsemicolon}{\kern0pt}\ \isaconst{gml{\isacharunderscore}{\kern0pt}jsig{\isachardot}{\kern0pt}gml{\isacharunderscore}{\kern0pt}Ty}\ \isavar{sS}\ \isavar{sMem}\ \isavar{W}\ \isavar{ent}\ \isavar{cT}\ \isavar{gU}\ \isavar{gBase}\ {\isacharparenleft}{\kern0pt}\isavar{A}\ {\isacharhash}{\kern0pt}\ \isavar{{\isasymGamma}}{\isacharparenright}{\kern0pt}\ \isavar{B}{\isacharsemicolon}{\kern0pt}\ \isaconst{gml{\isacharunderscore}{\kern0pt}jsig{\isachardot}{\kern0pt}gml{\isacharunderscore}{\kern0pt}Ty}\ \isavar{sS}\ \isavar{sMem}\ \isavar{W}\ \isavar{ent}\ \isavar{cT}\ \isavar{gU}\ \isavar{gBase}\ {\isacharparenleft}{\kern0pt}\isavar{jSig}\ \isavar{A}\ \isavar{B}\ {\isacharhash}{\kern0pt}\ \isavar{{\isasymGamma}}{\isacharparenright}{\kern0pt}\ \isavar{C}{\isacharsemicolon}{\kern0pt}\ \isaconst{gml{\isacharunderscore}{\kern0pt}jsig{\isachardot}{\kern0pt}gml{\isacharunderscore}{\kern0pt}El}\ \isavar{sS}\ \isavar{sMem}\ \isavar{W}\ \isavar{ent}\ \isavar{cT}\ \isavar{cO}\ \isavar{gU}\ \isavar{gBase}\ {\isacharparenleft}{\kern0pt}\isavar{B}\ {\isacharhash}{\kern0pt}\ \isavar{A}\ {\isacharhash}{\kern0pt}\ \isavar{{\isasymGamma}}{\isacharparenright}{\kern0pt}\ \isavar{d}\ {\isacharparenleft}{\kern0pt}\isavar{jmPair}\ \isavar{C}{\isacharparenright}{\kern0pt}{\isacharsemicolon}{\kern0pt}\ \isaconst{gml{\isacharunderscore}{\kern0pt}jsig{\isachardot}{\kern0pt}gml{\isacharunderscore}{\kern0pt}El}\ \isavar{sS}\ \isavar{sMem}\ \isavar{W}\ \isavar{ent}\ \isavar{cT}\ \isavar{cO}\ \isavar{gU}\ \isavar{gBase}\ \isavar{{\isasymGamma}}\ \isavar{a}\ \isavar{A}{\isacharsemicolon}{\kern0pt}\ \isaconst{gml{\isacharunderscore}{\kern0pt}jsig{\isachardot}{\kern0pt}gml{\isacharunderscore}{\kern0pt}El}\ \isavar{sS}\ \isavar{sMem}\ \isavar{W}\ \isavar{ent}\ \isavar{cT}\ \isavar{cO}\ \isavar{gU}\ \isavar{gBase}\ \isavar{{\isasymGamma}}\ \isavar{b}\ {\isacharparenleft}{\kern0pt}\isavar{jiT}\ \isavar{a}\ \isavar{B}{\isacharparenright}{\kern0pt}{\isasymrbrakk}\ {\isasymLongrightarrow}\ \isaconst{gml{\isacharunderscore}{\kern0pt}jsig{\isachardot}{\kern0pt}gml{\isacharunderscore}{\kern0pt}ElEq}\ \isavar{sS}\ \isavar{sEq}\ \isavar{sMem}\ \isavar{W}\ \isavar{ent}\ \isavar{cT}\ \isavar{cO}\ \isavar{gU}\ \isavar{gBase}\ \isavar{{\isasymGamma}}\ {\isacharparenleft}{\kern0pt}\isavar{jSpl}\ \isavar{C}\ \isavar{d}\ {\isacharparenleft}{\kern0pt}\isavar{jPair}\ \isavar{a}\ \isavar{b}{\isacharparenright}{\kern0pt}{\isacharparenright}{\kern0pt}\ {\isacharparenleft}{\kern0pt}\isavar{ji{\isadigit{2}}O}\ \isavar{a}\ \isavar{b}\ \isavar{d}{\isacharparenright}{\kern0pt}\ {\isacharparenleft}{\kern0pt}\isavar{jiT}\ {\isacharparenleft}{\kern0pt}\isavar{jPair}\ \isavar{a}\ \isavar{b}{\isacharparenright}{\kern0pt}\ \isavar{C}{\isacharparenright}{\kern0pt}}%
}%
\SNIP{Hybrids-Paper-Statements:context:gml-rulesG+1-0}{%
\isakeywordONE{context}\isamarkupfalse%
\ gml{\isacharunderscore}{\kern0pt}rulesG%
}%
\SNIP{Hybrids-Paper-Statements:thm:gml-soundG+1-0}{%
\isakeywordONE{thm}\isamarkupfalse%
\ gml{\isacharunderscore}{\kern0pt}soundG%
\isanewline%
}%
\SNIP{Hybrids-Paper-Statements:thm:gml-soundG+1-1}{%
\isa{{\isasymlbrakk}\isaconst{gml{\isacharunderscore}{\kern0pt}rulesG}\ \isavar{g}\ \isavar{Ty}\ \isavar{TyEq}\ \isavar{El}\ \isavar{ElEq}\ \isavar{Mor}{\isacharsemicolon}{\kern0pt}\ \isaconst{gml{\isacharunderscore}{\kern0pt}derGF}\ \isavar{g}\ \isavar{n}\ \isavar{J}{\isasymrbrakk}\ {\isasymLongrightarrow}\ \isaconst{gml{\isacharunderscore}{\kern0pt}rulesG{\isacharunderscore}{\kern0pt}fin{\isachardot}{\kern0pt}gml{\isacharunderscore}{\kern0pt}gholds}\ \isavar{Ty}\ \isavar{TyEq}\ \isavar{El}\ \isavar{ElEq}\ \isavar{Mor}\ \isavar{J}}%
}%
\SNIP{Hybrids-Paper-Statements:context:gml-ufsig+1-0}{%
\isakeywordONE{context}\isamarkupfalse%
\ gml{\isacharunderscore}{\kern0pt}ufsig%
}%
\SNIP{Hybrids-Paper-Statements:thm:gml-u-code-dec+1-0}{%
\isakeywordONE{thm}\isamarkupfalse%
\ gml{\isacharunderscore}{\kern0pt}u{\isacharunderscore}{\kern0pt}code{\isacharunderscore}{\kern0pt}dec%
\isanewline%
}%
\SNIP{Hybrids-Paper-Statements:thm:gml-u-code-dec+1-1}{%
\isa{\isaconst{gml{\isacharunderscore}{\kern0pt}ufsig}\ \isavar{sS}\ \isavar{sEq}\ \isavar{sMem}\ \isavar{sAll}\ \isavar{W}\ \isavar{HS}\ \isavar{ent}\ \isavar{gPi}\ \isavar{gSig}\ \isavar{gPlus}\ \isavar{gId}\ \isavar{gFin}\ \isavar{gNat}\ \isavar{gLam}\ \isavar{gApp}\ \isavar{gPair}\ \isavar{gSpl}\ \isavar{gInl}\ \isavar{gInr}\ \isavar{gCase}\ \isavar{gRefl}\ \isavar{gFinEl}\ \isavar{gFinRec}\ \isavar{gZero}\ \isavar{gSuc}\ \isavar{gRec}\ \isavar{gU}\ {\isasymLongrightarrow}\ \isaconst{gml{\isacharunderscore}{\kern0pt}ufsig{\isachardot}{\kern0pt}gml{\isacharunderscore}{\kern0pt}ucT}\ \isavar{gPi}\ \isavar{gSig}\ \isavar{gPlus}\ \isavar{gId}\ \isavar{gFin}\ \isavar{gNat}\ \isavar{gLam}\ \isavar{gApp}\ \isavar{gPair}\ \isavar{gSpl}\ \isavar{gInl}\ \isavar{gInr}\ \isavar{gCase}\ \isavar{gRefl}\ \isavar{gFinEl}\ \isavar{gFinRec}\ \isavar{gZero}\ \isavar{gSuc}\ \isavar{gRec}\ \isavar{{\isasymtau}}\ \isavar{u}\ {\isacharparenleft}{\kern0pt}\isaconst{gmluT}\ {\isacharparenleft}{\kern0pt}\isaconst{gmluCPi}\ \isavar{a}\ \isavar{b}{\isacharparenright}{\kern0pt}{\isacharparenright}{\kern0pt}\ {\isacharequal}{\kern0pt}\ \isaconst{gml{\isacharunderscore}{\kern0pt}ufsig{\isachardot}{\kern0pt}gml{\isacharunderscore}{\kern0pt}ucT}\ \isavar{gPi}\ \isavar{gSig}\ \isavar{gPlus}\ \isavar{gId}\ \isavar{gFin}\ \isavar{gNat}\ \isavar{gLam}\ \isavar{gApp}\ \isavar{gPair}\ \isavar{gSpl}\ \isavar{gInl}\ \isavar{gInr}\ \isavar{gCase}\ \isavar{gRefl}\ \isavar{gFinEl}\ \isavar{gFinRec}\ \isavar{gZero}\ \isavar{gSuc}\ \isavar{gRec}\ \isavar{{\isasymtau}}\ \isavar{u}\ {\isacharparenleft}{\kern0pt}\isaconst{gmluPi}\ {\isacharparenleft}{\kern0pt}\isaconst{gmluT}\ \isavar{a}{\isacharparenright}{\kern0pt}\ {\isacharparenleft}{\kern0pt}\isaconst{gmluT}\ \isavar{b}{\isacharparenright}{\kern0pt}{\isacharparenright}{\kern0pt}\isasep\isanewline%
}%
\SNIP{Hybrids-Paper-Statements:thm:gml-u-code-dec+1-2}{%
\isaconst{gml{\isacharunderscore}{\kern0pt}ufsig}\ \isavar{sS}\ \isavar{sEq}\ \isavar{sMem}\ \isavar{sAll}\ \isavar{W}\ \isavar{HS}\ \isavar{ent}\ \isavar{gPi}\ \isavar{gSig}\ \isavar{gPlus}\ \isavar{gId}\ \isavar{gFin}\ \isavar{gNat}\ \isavar{gLam}\ \isavar{gApp}\ \isavar{gPair}\ \isavar{gSpl}\ \isavar{gInl}\ \isavar{gInr}\ \isavar{gCase}\ \isavar{gRefl}\ \isavar{gFinEl}\ \isavar{gFinRec}\ \isavar{gZero}\ \isavar{gSuc}\ \isavar{gRec}\ \isavar{gU}\ {\isasymLongrightarrow}\ \isaconst{gml{\isacharunderscore}{\kern0pt}ufsig{\isachardot}{\kern0pt}gml{\isacharunderscore}{\kern0pt}ucT}\ \isavar{gPi}\ \isavar{gSig}\ \isavar{gPlus}\ \isavar{gId}\ \isavar{gFin}\ \isavar{gNat}\ \isavar{gLam}\ \isavar{gApp}\ \isavar{gPair}\ \isavar{gSpl}\ \isavar{gInl}\ \isavar{gInr}\ \isavar{gCase}\ \isavar{gRefl}\ \isavar{gFinEl}\ \isavar{gFinRec}\ \isavar{gZero}\ \isavar{gSuc}\ \isavar{gRec}\ \isavar{{\isasymtau}}\ \isavar{u}\ {\isacharparenleft}{\kern0pt}\isaconst{gmluT}\ {\isacharparenleft}{\kern0pt}\isaconst{gmluCSig}\ \isavar{a}\ \isavar{b}{\isacharparenright}{\kern0pt}{\isacharparenright}{\kern0pt}\ {\isacharequal}{\kern0pt}\ \isaconst{gml{\isacharunderscore}{\kern0pt}ufsig{\isachardot}{\kern0pt}gml{\isacharunderscore}{\kern0pt}ucT}\ \isavar{gPi}\ \isavar{gSig}\ \isavar{gPlus}\ \isavar{gId}\ \isavar{gFin}\ \isavar{gNat}\ \isavar{gLam}\ \isavar{gApp}\ \isavar{gPair}\ \isavar{gSpl}\ \isavar{gInl}\ \isavar{gInr}\ \isavar{gCase}\ \isavar{gRefl}\ \isavar{gFinEl}\ \isavar{gFinRec}\ \isavar{gZero}\ \isavar{gSuc}\ \isavar{gRec}\ \isavar{{\isasymtau}}\ \isavar{u}\ {\isacharparenleft}{\kern0pt}\isaconst{gmluSig}\ {\isacharparenleft}{\kern0pt}\isaconst{gmluT}\ \isavar{a}{\isacharparenright}{\kern0pt}\ {\isacharparenleft}{\kern0pt}\isaconst{gmluT}\ \isavar{b}{\isacharparenright}{\kern0pt}{\isacharparenright}{\kern0pt}\isasep\isanewline%
}%
\SNIP{Hybrids-Paper-Statements:thm:gml-u-code-dec+1-3}{%
\isaconst{gml{\isacharunderscore}{\kern0pt}ufsig}\ \isavar{sS}\ \isavar{sEq}\ \isavar{sMem}\ \isavar{sAll}\ \isavar{W}\ \isavar{HS}\ \isavar{ent}\ \isavar{gPi}\ \isavar{gSig}\ \isavar{gPlus}\ \isavar{gId}\ \isavar{gFin}\ \isavar{gNat}\ \isavar{gLam}\ \isavar{gApp}\ \isavar{gPair}\ \isavar{gSpl}\ \isavar{gInl}\ \isavar{gInr}\ \isavar{gCase}\ \isavar{gRefl}\ \isavar{gFinEl}\ \isavar{gFinRec}\ \isavar{gZero}\ \isavar{gSuc}\ \isavar{gRec}\ \isavar{gU}\ {\isasymLongrightarrow}\ \isaconst{gml{\isacharunderscore}{\kern0pt}ufsig{\isachardot}{\kern0pt}gml{\isacharunderscore}{\kern0pt}ucT}\ \isavar{gPi}\ \isavar{gSig}\ \isavar{gPlus}\ \isavar{gId}\ \isavar{gFin}\ \isavar{gNat}\ \isavar{gLam}\ \isavar{gApp}\ \isavar{gPair}\ \isavar{gSpl}\ \isavar{gInl}\ \isavar{gInr}\ \isavar{gCase}\ \isavar{gRefl}\ \isavar{gFinEl}\ \isavar{gFinRec}\ \isavar{gZero}\ \isavar{gSuc}\ \isavar{gRec}\ \isavar{{\isasymtau}}\ \isavar{u}\ {\isacharparenleft}{\kern0pt}\isaconst{gmluT}\ {\isacharparenleft}{\kern0pt}\isaconst{gmluCPlus}\ \isavar{a}\ \isavar{b}{\isacharparenright}{\kern0pt}{\isacharparenright}{\kern0pt}\ {\isacharequal}{\kern0pt}\ \isaconst{gml{\isacharunderscore}{\kern0pt}ufsig{\isachardot}{\kern0pt}gml{\isacharunderscore}{\kern0pt}ucT}\ \isavar{gPi}\ \isavar{gSig}\ \isavar{gPlus}\ \isavar{gId}\ \isavar{gFin}\ \isavar{gNat}\ \isavar{gLam}\ \isavar{gApp}\ \isavar{gPair}\ \isavar{gSpl}\ \isavar{gInl}\ \isavar{gInr}\ \isavar{gCase}\ \isavar{gRefl}\ \isavar{gFinEl}\ \isavar{gFinRec}\ \isavar{gZero}\ \isavar{gSuc}\ \isavar{gRec}\ \isavar{{\isasymtau}}\ \isavar{u}\ {\isacharparenleft}{\kern0pt}\isaconst{gmluPlus}\ {\isacharparenleft}{\kern0pt}\isaconst{gmluT}\ \isavar{a}{\isacharparenright}{\kern0pt}\ {\isacharparenleft}{\kern0pt}\isaconst{gmluT}\ \isavar{b}{\isacharparenright}{\kern0pt}{\isacharparenright}{\kern0pt}\isasep\isanewline%
}%
\SNIP{Hybrids-Paper-Statements:thm:gml-u-code-dec+1-4}{%
\isaconst{gml{\isacharunderscore}{\kern0pt}ufsig}\ \isavar{sS}\ \isavar{sEq}\ \isavar{sMem}\ \isavar{sAll}\ \isavar{W}\ \isavar{HS}\ \isavar{ent}\ \isavar{gPi}\ \isavar{gSig}\ \isavar{gPlus}\ \isavar{gId}\ \isavar{gFin}\ \isavar{gNat}\ \isavar{gLam}\ \isavar{gApp}\ \isavar{gPair}\ \isavar{gSpl}\ \isavar{gInl}\ \isavar{gInr}\ \isavar{gCase}\ \isavar{gRefl}\ \isavar{gFinEl}\ \isavar{gFinRec}\ \isavar{gZero}\ \isavar{gSuc}\ \isavar{gRec}\ \isavar{gU}\ {\isasymLongrightarrow}\ \isaconst{gml{\isacharunderscore}{\kern0pt}ufsig{\isachardot}{\kern0pt}gml{\isacharunderscore}{\kern0pt}ucT}\ \isavar{gPi}\ \isavar{gSig}\ \isavar{gPlus}\ \isavar{gId}\ \isavar{gFin}\ \isavar{gNat}\ \isavar{gLam}\ \isavar{gApp}\ \isavar{gPair}\ \isavar{gSpl}\ \isavar{gInl}\ \isavar{gInr}\ \isavar{gCase}\ \isavar{gRefl}\ \isavar{gFinEl}\ \isavar{gFinRec}\ \isavar{gZero}\ \isavar{gSuc}\ \isavar{gRec}\ \isavar{{\isasymtau}}\ \isavar{u}\ {\isacharparenleft}{\kern0pt}\isaconst{gmluT}\ {\isacharparenleft}{\kern0pt}\isaconst{gmluCId}\ \isavar{a}\ \isavar{x}\ \isavar{y}{\isacharparenright}{\kern0pt}{\isacharparenright}{\kern0pt}\ {\isacharequal}{\kern0pt}\ \isaconst{gml{\isacharunderscore}{\kern0pt}ufsig{\isachardot}{\kern0pt}gml{\isacharunderscore}{\kern0pt}ucT}\ \isavar{gPi}\ \isavar{gSig}\ \isavar{gPlus}\ \isavar{gId}\ \isavar{gFin}\ \isavar{gNat}\ \isavar{gLam}\ \isavar{gApp}\ \isavar{gPair}\ \isavar{gSpl}\ \isavar{gInl}\ \isavar{gInr}\ \isavar{gCase}\ \isavar{gRefl}\ \isavar{gFinEl}\ \isavar{gFinRec}\ \isavar{gZero}\ \isavar{gSuc}\ \isavar{gRec}\ \isavar{{\isasymtau}}\ \isavar{u}\ {\isacharparenleft}{\kern0pt}\isaconst{gmluId}\ {\isacharparenleft}{\kern0pt}\isaconst{gmluT}\ \isavar{a}{\isacharparenright}{\kern0pt}\ \isavar{x}\ \isavar{y}{\isacharparenright}{\kern0pt}\isasep\isanewline%
}%
\SNIP{Hybrids-Paper-Statements:thm:gml-u-code-dec+1-5}{%
\isaconst{gml{\isacharunderscore}{\kern0pt}ufsig}\ \isavar{sS}\ \isavar{sEq}\ \isavar{sMem}\ \isavar{sAll}\ \isavar{W}\ \isavar{HS}\ \isavar{ent}\ \isavar{gPi}\ \isavar{gSig}\ \isavar{gPlus}\ \isavar{gId}\ \isavar{gFin}\ \isavar{gNat}\ \isavar{gLam}\ \isavar{gApp}\ \isavar{gPair}\ \isavar{gSpl}\ \isavar{gInl}\ \isavar{gInr}\ \isavar{gCase}\ \isavar{gRefl}\ \isavar{gFinEl}\ \isavar{gFinRec}\ \isavar{gZero}\ \isavar{gSuc}\ \isavar{gRec}\ \isavar{gU}\ {\isasymLongrightarrow}\ \isaconst{gml{\isacharunderscore}{\kern0pt}ufsig{\isachardot}{\kern0pt}gml{\isacharunderscore}{\kern0pt}ucT}\ \isavar{gPi}\ \isavar{gSig}\ \isavar{gPlus}\ \isavar{gId}\ \isavar{gFin}\ \isavar{gNat}\ \isavar{gLam}\ \isavar{gApp}\ \isavar{gPair}\ \isavar{gSpl}\ \isavar{gInl}\ \isavar{gInr}\ \isavar{gCase}\ \isavar{gRefl}\ \isavar{gFinEl}\ \isavar{gFinRec}\ \isavar{gZero}\ \isavar{gSuc}\ \isavar{gRec}\ \isavar{{\isasymtau}}\ \isavar{u}\ {\isacharparenleft}{\kern0pt}\isaconst{gmluT}\ {\isacharparenleft}{\kern0pt}\isaconst{gmluCFin}\ \isavar{k}{\isacharparenright}{\kern0pt}{\isacharparenright}{\kern0pt}\ {\isacharequal}{\kern0pt}\ \isaconst{gml{\isacharunderscore}{\kern0pt}ufsig{\isachardot}{\kern0pt}gml{\isacharunderscore}{\kern0pt}ucT}\ \isavar{gPi}\ \isavar{gSig}\ \isavar{gPlus}\ \isavar{gId}\ \isavar{gFin}\ \isavar{gNat}\ \isavar{gLam}\ \isavar{gApp}\ \isavar{gPair}\ \isavar{gSpl}\ \isavar{gInl}\ \isavar{gInr}\ \isavar{gCase}\ \isavar{gRefl}\ \isavar{gFinEl}\ \isavar{gFinRec}\ \isavar{gZero}\ \isavar{gSuc}\ \isavar{gRec}\ \isavar{{\isasymtau}}\ \isavar{u}\ {\isacharparenleft}{\kern0pt}\isaconst{gmluFin}\ \isavar{k}{\isacharparenright}{\kern0pt}\isasep\isanewline%
}%
\SNIP{Hybrids-Paper-Statements:thm:gml-u-code-dec+1-6}{%
\isaconst{gml{\isacharunderscore}{\kern0pt}ufsig}\ \isavar{sS}\ \isavar{sEq}\ \isavar{sMem}\ \isavar{sAll}\ \isavar{W}\ \isavar{HS}\ \isavar{ent}\ \isavar{gPi}\ \isavar{gSig}\ \isavar{gPlus}\ \isavar{gId}\ \isavar{gFin}\ \isavar{gNat}\ \isavar{gLam}\ \isavar{gApp}\ \isavar{gPair}\ \isavar{gSpl}\ \isavar{gInl}\ \isavar{gInr}\ \isavar{gCase}\ \isavar{gRefl}\ \isavar{gFinEl}\ \isavar{gFinRec}\ \isavar{gZero}\ \isavar{gSuc}\ \isavar{gRec}\ \isavar{gU}\ {\isasymLongrightarrow}\ \isaconst{gml{\isacharunderscore}{\kern0pt}ufsig{\isachardot}{\kern0pt}gml{\isacharunderscore}{\kern0pt}ucT}\ \isavar{gPi}\ \isavar{gSig}\ \isavar{gPlus}\ \isavar{gId}\ \isavar{gFin}\ \isavar{gNat}\ \isavar{gLam}\ \isavar{gApp}\ \isavar{gPair}\ \isavar{gSpl}\ \isavar{gInl}\ \isavar{gInr}\ \isavar{gCase}\ \isavar{gRefl}\ \isavar{gFinEl}\ \isavar{gFinRec}\ \isavar{gZero}\ \isavar{gSuc}\ \isavar{gRec}\ \isavar{{\isasymtau}}\ \isavar{u}\ {\isacharparenleft}{\kern0pt}\isaconst{gmluT}\ \isaconst{gmluCNat}{\isacharparenright}{\kern0pt}\ {\isacharequal}{\kern0pt}\ \isaconst{gml{\isacharunderscore}{\kern0pt}ufsig{\isachardot}{\kern0pt}gml{\isacharunderscore}{\kern0pt}ucT}\ \isavar{gPi}\ \isavar{gSig}\ \isavar{gPlus}\ \isavar{gId}\ \isavar{gFin}\ \isavar{gNat}\ \isavar{gLam}\ \isavar{gApp}\ \isavar{gPair}\ \isavar{gSpl}\ \isavar{gInl}\ \isavar{gInr}\ \isavar{gCase}\ \isavar{gRefl}\ \isavar{gFinEl}\ \isavar{gFinRec}\ \isavar{gZero}\ \isavar{gSuc}\ \isavar{gRec}\ \isavar{{\isasymtau}}\ \isavar{u}\ \isaconst{gmluNat}}%
}%
\SNIP{Hybrids-Paper-Statements:context:gz-fpmodel-core+3-0}{%
\isakeywordONE{context}\isamarkupfalse%
\ gz{\isacharunderscore}{\kern0pt}fpmodel{\isacharunderscore}{\kern0pt}core%
}%
\SNIP{Hybrids-Paper-Statements:thm:gml-u-fin-no01+1-0}{%
\isakeywordONE{thm}\isamarkupfalse%
\ gml{\isacharunderscore}{\kern0pt}u{\isacharunderscore}{\kern0pt}fin{\isacharunderscore}{\kern0pt}no{\isadigit{0}}{\isadigit{1}}%
\isanewline%
}%
\SNIP{Hybrids-Paper-Statements:thm:gml-u-fin-no01+1-1}{%
\isa{{\isasymlbrakk}\isaconst{gz{\isacharunderscore}{\kern0pt}fpmodel{\isacharunderscore}{\kern0pt}core}\ \isavar{mem}\ \isavar{memp}\ \isavar{mpair}\ \isavar{muni}\ \isavar{mpow}\ \isavar{mrep}\ \isavar{msep}\ \isavar{momg}\ \isavar{mch}\ \isavar{gzh}\ \isavar{gzv}{\isacharsemicolon}{\kern0pt}\ \isaconst{gzf{\isacharunderscore}{\kern0pt}frm{\isachardot}{\kern0pt}gml{\isacharunderscore}{\kern0pt}psat}\ \isavar{mem}\ \isavar{{\isasymeta}}\ \isaconst{gml{\isacharunderscore}{\kern0pt}uZF}\ \isaconst{True}{\isasymrbrakk}\ {\isasymLongrightarrow}\ {\isasymnot}\ \isaconst{gzf{\isacharunderscore}{\kern0pt}ent}\ {\isacharbraceleft}{\kern0pt}{\isacharbraceright}{\kern0pt}\ {\isacharbraceleft}{\kern0pt}{\isacharbar}{\kern0pt}\isaconst{gzS}\ \isactrlbold v\isactrlsub {\isadigit{0}}{\isacharcomma}{\kern0pt}\ \isaconst{gml{\isacharunderscore}{\kern0pt}uZF}{\isacharbar}{\kern0pt}{\isacharbraceright}{\kern0pt}\ {\isacharparenleft}{\kern0pt}\isactrlbold {\isadigit{0}}\ \isactrlbold {\isacharequal}{\kern0pt}\ \isactrlbold {\isadigit{1}}{\isacharparenright}{\kern0pt}}%
}%
\SNIP{Hybrids-Paper-Statements:thm:gtg-ac-true+1-0}{%
\isakeywordONE{thm}\isamarkupfalse%
\ gtg{\isacharunderscore}{\kern0pt}ac{\isacharunderscore}{\kern0pt}true%
\isanewline%
}%
\SNIP{Hybrids-Paper-Statements:thm:gtg-ac-true+1-1}{%
\isa{{\isasymlbrakk}\isaconst{gz{\isacharunderscore}{\kern0pt}fpmodel{\isacharunderscore}{\kern0pt}core}\ \isavar{mem}\ \isavar{memp}\ \isavar{mpair}\ \isavar{muni}\ \isavar{mpow}\ \isavar{mrep}\ \isavar{msep}\ \isavar{momg}\ \isavar{mch}\ \isavar{gzh}\ \isavar{gzv}{\isacharsemicolon}{\kern0pt}\ \isaconst{gzf{\isacharunderscore}{\kern0pt}frm{\isachardot}{\kern0pt}gml{\isacharunderscore}{\kern0pt}psat}\ \isavar{mem}\ {\isacharparenleft}{\kern0pt}{\isasymlambda}{\isacharunderscore}{\kern0pt}{\isachardot}{\kern0pt}\ \isavar{u}{\isacharparenright}{\kern0pt}\ \isaconst{gml{\isacharunderscore}{\kern0pt}uZ}\ \isaconst{True}{\isasymrbrakk}\ {\isasymLongrightarrow}\ \isaconst{gtg{\isacharunderscore}{\kern0pt}zv}\ {\isacharparenleft}{\kern0pt}{\isasymlambda}\isabound{z}{\isachardot}{\kern0pt}\ \isavar{mem}\ \isabound{z}\ \isavar{u}{\isacharparenright}{\kern0pt}\ \isavar{mem}\ \isavar{{\isasymeta}}\ {\isacharparenleft}{\kern0pt}\isaconst{zf{\isacharunderscore}{\kern0pt}syntax{\isachardot}{\kern0pt}zf{\isacharunderscore}{\kern0pt}ac}\ {\isasymlbrace}\isaconst{roNot}{\isasymrbrace}\ {\isasymlbrace}\isaconst{roOr}{\isasymrbrace}\ {\isasymlbrace}\isaconst{roEq}{\isasymrbrace}\ {\isadigit{1}}{\isadigit{0}}\ {\isadigit{1}}{\isadigit{1}}{\isacharparenright}{\kern0pt}}%
}%
\SNIP{Hybrids-Paper-Statements:thm:gtg-pibCh-gzJW+1-0}{%
\isakeywordONE{thm}\isamarkupfalse%
\ gtg{\isacharunderscore}{\kern0pt}pibCh{\isacharunderscore}{\kern0pt}gzJW%
\isanewline%
}%
\SNIP{Hybrids-Paper-Statements:thm:gtg-pibCh-gzJW+1-1}{%
\isa{\isaconst{gz{\isacharunderscore}{\kern0pt}fpmodel{\isacharunderscore}{\kern0pt}core}\ \isavar{mem}\ \isavar{memp}\ \isavar{mpair}\ \isavar{muni}\ \isavar{mpow}\ \isavar{mrep}\ \isavar{msep}\ \isavar{momg}\ \isavar{mch}\ \isavar{gzh}\ \isavar{gzv}\ {\isasymLongrightarrow}\ \isaconst{gtg{\isacharunderscore}{\kern0pt}pibCh}\ \isaconst{gzS}\ \isaconst{gzEq}\ \isaconst{gzMem}\ \isaconst{gzAll}\ {\isacharparenleft}{\kern0pt}\isaconst{wftx}\ \isaconst{gzE}{\isacharparenright}{\kern0pt}\ {\isacharparenleft}{\kern0pt}\isaconst{hstepx}\ \isaconst{gzE}{\isacharparenright}{\kern0pt}\ {\isacharparenleft}{\kern0pt}\isaconst{gzf{\isacharunderscore}{\kern0pt}evalA{\isachardot}{\kern0pt}gzJW}\ \isavar{gzv}{\isacharparenright}{\kern0pt}\ \isaconst{gzEmp}\ \isaconst{gzPair}\ \isaconst{gzUni}\ \isaconst{gzPow}\ \isaconst{gzSep}\ \isaconst{gzRep}\ \isaconst{gzCh}}%
}%
\SNIP{Hybrids-Paper-Statements:thm:gtg-rep-sem+1-0}{%
\isakeywordONE{thm}\isamarkupfalse%
\ gtg{\isacharunderscore}{\kern0pt}rep{\isacharunderscore}{\kern0pt}sem%
\isanewline%
}%
\SNIP{Hybrids-Paper-Statements:thm:gtg-rep-sem+1-1}{%
\isa{{\isasymlbrakk}\isaconst{gz{\isacharunderscore}{\kern0pt}fpmodel{\isacharunderscore}{\kern0pt}core}\ \isavar{mem}\ \isavar{memp}\ \isavar{mpair}\ \isavar{muni}\ \isavar{mpow}\ \isavar{mrep}\ \isavar{msep}\ \isavar{momg}\ \isavar{mch}\ \isavar{gzh}\ \isavar{gzv}{\isacharsemicolon}{\kern0pt}\ \isaconst{gtg{\isacharunderscore}{\kern0pt}zv}\ {\isacharparenleft}{\kern0pt}{\isasymlambda}{\isacharunderscore}{\kern0pt}{\isachardot}{\kern0pt}\ \isaconst{True}{\isacharparenright}{\kern0pt}\ \isavar{mem}\ {\isacharparenleft}{\kern0pt}{\isasymlambda}{\isacharunderscore}{\kern0pt}{\isachardot}{\kern0pt}\ \isavar{u}{\isacharparenright}{\kern0pt}\ \isaconst{gtg{\isacharunderscore}{\kern0pt}cUniv{\isadigit{0}}}{\isacharsemicolon}{\kern0pt}\ \isaconst{gtg{\isacharunderscore}{\kern0pt}dfn}\ \isavar{mem}\ \isavar{Q}{\isacharsemicolon}{\kern0pt}\ \isavar{mem}\ \isavar{A}\ \isavar{u}{\isacharsemicolon}{\kern0pt}\ {\isasymAnd}\isabound{x}\ \isabound{y}\ \isabound{z}{\isachardot}{\kern0pt}\ {\isasymlbrakk}\isavar{mem}\ \isabound{x}\ \isavar{u}{\isacharsemicolon}{\kern0pt}\ \isavar{mem}\ \isabound{y}\ \isavar{u}{\isacharsemicolon}{\kern0pt}\ \isavar{mem}\ \isabound{z}\ \isavar{u}{\isacharsemicolon}{\kern0pt}\ \isavar{mem}\ \isabound{x}\ \isavar{A}{\isacharsemicolon}{\kern0pt}\ \isavar{Q}\ {\isacharparenleft}{\kern0pt}\isaconst{case{\isacharunderscore}{\kern0pt}nat}\ \isabound{x}\ {\isacharparenleft}{\kern0pt}\isaconst{case{\isacharunderscore}{\kern0pt}nat}\ \isabound{y}\ \isavar{{\isasymrho}{\isadigit{0}}{\isachardot}{\kern0pt}{\isadigit{0}}}{\isacharparenright}{\kern0pt}{\isacharparenright}{\kern0pt}{\isacharsemicolon}{\kern0pt}\ \isavar{Q}\ {\isacharparenleft}{\kern0pt}\isaconst{case{\isacharunderscore}{\kern0pt}nat}\ \isabound{x}\ {\isacharparenleft}{\kern0pt}\isaconst{case{\isacharunderscore}{\kern0pt}nat}\ \isabound{z}\ \isavar{{\isasymrho}{\isadigit{0}}{\isachardot}{\kern0pt}{\isadigit{0}}}{\isacharparenright}{\kern0pt}{\isacharparenright}{\kern0pt}{\isasymrbrakk}\ {\isasymLongrightarrow}\ \isabound{y}\ {\isacharequal}{\kern0pt}\ \isabound{z}{\isasymrbrakk}\ {\isasymLongrightarrow}\ {\isasymexists}\isabound{B}{\isachardot}{\kern0pt}\ \isavar{mem}\ \isabound{B}\ \isavar{u}\ {\isasymand}\ {\isacharparenleft}{\kern0pt}{\isasymforall}\isabound{w}{\isachardot}{\kern0pt}\ \isavar{mem}\ \isabound{w}\ \isavar{u}\ {\isasymlongrightarrow}\ \isavar{mem}\ \isabound{w}\ \isabound{B}\ {\isacharequal}{\kern0pt}\ {\isacharparenleft}{\kern0pt}{\isasymexists}\isabound{x}{\isachardot}{\kern0pt}\ \isavar{mem}\ \isabound{x}\ \isavar{u}\ {\isasymand}\ \isavar{mem}\ \isabound{x}\ \isavar{A}\ {\isasymand}\ \isavar{Q}\ {\isacharparenleft}{\kern0pt}\isaconst{case{\isacharunderscore}{\kern0pt}nat}\ \isabound{x}\ {\isacharparenleft}{\kern0pt}\isaconst{case{\isacharunderscore}{\kern0pt}nat}\ \isabound{w}\ \isavar{{\isasymrho}{\isadigit{0}}{\isachardot}{\kern0pt}{\isadigit{0}}}{\isacharparenright}{\kern0pt}{\isacharparenright}{\kern0pt}{\isacharparenright}{\kern0pt}{\isacharparenright}{\kern0pt}}%
}%
\SNIP{Hybrids-Paper-Statements:thm:gtg-univ-zf-true+1-0}{%
\isakeywordONE{thm}\isamarkupfalse%
\ gtg{\isacharunderscore}{\kern0pt}univ{\isacharunderscore}{\kern0pt}zf{\isacharunderscore}{\kern0pt}true%
\isanewline%
}%
\SNIP{Hybrids-Paper-Statements:thm:gtg-univ-zf-true+1-1}{%
\isa{{\isasymlbrakk}\isaconst{gz{\isacharunderscore}{\kern0pt}fpmodel{\isacharunderscore}{\kern0pt}core}\ \isavar{mem}\ \isavar{memp}\ \isavar{mpair}\ \isavar{muni}\ \isavar{mpow}\ \isavar{mrep}\ \isavar{msep}\ \isavar{momg}\ \isavar{mch}\ \isavar{gzh}\ \isavar{gzv}{\isacharsemicolon}{\kern0pt}\ \isaconst{gzf{\isacharunderscore}{\kern0pt}frm{\isachardot}{\kern0pt}gml{\isacharunderscore}{\kern0pt}psat}\ \isavar{mem}\ {\isacharparenleft}{\kern0pt}{\isasymlambda}{\isacharunderscore}{\kern0pt}{\isachardot}{\kern0pt}\ \isavar{u}{\isacharparenright}{\kern0pt}\ \isaconst{gml{\isacharunderscore}{\kern0pt}uZ}\ \isaconst{True}{\isacharsemicolon}{\kern0pt}\ \isaconst{gtg{\isacharunderscore}{\kern0pt}zfax}\ \isavar{ax}{\isasymrbrakk}\ {\isasymLongrightarrow}\ \isaconst{gtg{\isacharunderscore}{\kern0pt}zv}\ {\isacharparenleft}{\kern0pt}{\isasymlambda}\isabound{z}{\isachardot}{\kern0pt}\ \isavar{mem}\ \isabound{z}\ \isavar{u}{\isacharparenright}{\kern0pt}\ \isavar{mem}\ \isavar{{\isasymeta}}\ \isavar{ax}}%
}%
\SNIP{Hybrids-Paper-Statements:thm:gzf-ent-gzJW-fin-A+1-0}{%
\isakeywordONE{thm}\isamarkupfalse%
\ gzf{\isacharunderscore}{\kern0pt}ent{\isacharunderscore}{\kern0pt}gzJW{\isacharunderscore}{\kern0pt}fin{\isacharunderscore}{\kern0pt}A%
\isanewline%
}%
\SNIP{Hybrids-Paper-Statements:thm:gzf-ent-gzJW-fin-A+1-1}{%
\isa{{\isasymlbrakk}\isaconst{gz{\isacharunderscore}{\kern0pt}fpmodel{\isacharunderscore}{\kern0pt}core}\ \isavar{mem}\ \isavar{memp}\ \isavar{mpair}\ \isavar{muni}\ \isavar{mpow}\ \isavar{mrep}\ \isavar{msep}\ \isavar{momg}\ \isavar{mch}\ \isavar{gzh}\ \isavar{gzv}{\isacharsemicolon}{\kern0pt}\ \isaconst{PInf}\ {\isasymnotin}\ \isavar{gp}{\isacharsemicolon}{\kern0pt}\ \isaconst{gzf{\isacharunderscore}{\kern0pt}ent}\ \isavar{gp}\ \isavar{{\isasymGamma}}\ \isavar{c}{\isasymrbrakk}\ {\isasymLongrightarrow}\ \isaconst{gzf{\isacharunderscore}{\kern0pt}evalA{\isachardot}{\kern0pt}gzJW}\ \isavar{gzv}\ \isavar{{\isasymGamma}}\ \isavar{c}}%
}%
\SNIP{Hybrids-Paper-Statements:context:gz-fpmodel+3-0}{%
\isakeywordONE{context}\isamarkupfalse%
\ gz{\isacharunderscore}{\kern0pt}fpmodel%
}%
\SNIP{Hybrids-Paper-Statements:thm:gml-u-no01+1-0}{%
\isakeywordONE{thm}\isamarkupfalse%
\ gml{\isacharunderscore}{\kern0pt}u{\isacharunderscore}{\kern0pt}no{\isadigit{0}}{\isadigit{1}}%
\isanewline%
}%
\SNIP{Hybrids-Paper-Statements:thm:gml-u-no01+1-1}{%
\isa{{\isasymlbrakk}\isaconst{gz{\isacharunderscore}{\kern0pt}fpmodel}\ \isavar{mem}\ \isavar{memp}\ \isavar{mpair}\ \isavar{muni}\ \isavar{mpow}\ \isavar{mrep}\ \isavar{msep}\ \isavar{momg}\ \isavar{mch}\ \isavar{gzh}\ \isavar{gzv}{\isacharsemicolon}{\kern0pt}\ \isaconst{gzf{\isacharunderscore}{\kern0pt}frm{\isachardot}{\kern0pt}gml{\isacharunderscore}{\kern0pt}psat}\ \isavar{mem}\ \isavar{{\isasymeta}}\ \isaconst{gml{\isacharunderscore}{\kern0pt}uZ}\ \isaconst{True}{\isasymrbrakk}\ {\isasymLongrightarrow}\ {\isasymnot}\ \isaconst{gzf{\isacharunderscore}{\kern0pt}ent}\ \isavar{gp}\ {\isacharbraceleft}{\kern0pt}{\isacharbar}{\kern0pt}\isaconst{gzS}\ \isactrlbold v\isactrlsub {\isadigit{0}}{\isacharcomma}{\kern0pt}\ \isaconst{gml{\isacharunderscore}{\kern0pt}uZ}{\isacharbar}{\kern0pt}{\isacharbraceright}{\kern0pt}\ {\isacharparenleft}{\kern0pt}\isactrlbold {\isadigit{0}}\ \isactrlbold {\isacharequal}{\kern0pt}\ \isactrlbold {\isadigit{1}}{\isacharparenright}{\kern0pt}}%
}%
\SNIP{Hybrids-Paper-Statements:thm:gzf-ent-gzJW-A+1-0}{%
\isakeywordONE{thm}\isamarkupfalse%
\ gzf{\isacharunderscore}{\kern0pt}ent{\isacharunderscore}{\kern0pt}gzJW{\isacharunderscore}{\kern0pt}A%
\isanewline%
}%
\SNIP{Hybrids-Paper-Statements:thm:gzf-ent-gzJW-A+1-1}{%
\isa{{\isasymlbrakk}\isaconst{gz{\isacharunderscore}{\kern0pt}fpmodel}\ \isavar{mem}\ \isavar{memp}\ \isavar{mpair}\ \isavar{muni}\ \isavar{mpow}\ \isavar{mrep}\ \isavar{msep}\ \isavar{momg}\ \isavar{mch}\ \isavar{gzh}\ \isavar{gzv}{\isacharsemicolon}{\kern0pt}\ \isaconst{gzf{\isacharunderscore}{\kern0pt}ent}\ \isavar{gp}\ \isavar{{\isasymGamma}}\ \isavar{c}{\isasymrbrakk}\ {\isasymLongrightarrow}\ \isaconst{gzf{\isacharunderscore}{\kern0pt}evalA{\isachardot}{\kern0pt}gzJW}\ \isavar{gzv}\ \isavar{{\isasymGamma}}\ \isavar{c}}%
}%
\SNIP{Hybrids-Paper-Statements:context:gml-urules+1-0}{%
\isakeywordONE{context}\isamarkupfalse%
\ gml{\isacharunderscore}{\kern0pt}urules%
}%
\SNIP{Hybrids-Paper-Statements:thm:gml-usound+1-0}{%
\isakeywordONE{thm}\isamarkupfalse%
\ gml{\isacharunderscore}{\kern0pt}usound%
\isanewline%
}%
\SNIP{Hybrids-Paper-Statements:thm:gml-usound+1-1}{%
\isa{{\isasymlbrakk}\isaconst{gml{\isacharunderscore}{\kern0pt}urules}\ \isavar{Ty}\ \isavar{TyEq}\ \isavar{El}\ \isavar{ElEq}\ \isavar{Mor}{\isacharsemicolon}{\kern0pt}\ \isaconst{gml{\isacharunderscore}{\kern0pt}uderF}\ \isavar{n}\ \isavar{J}{\isasymrbrakk}\ {\isasymLongrightarrow}\ \isaconst{gml{\isacharunderscore}{\kern0pt}urules{\isacharunderscore}{\kern0pt}fin{\isachardot}{\kern0pt}gml{\isacharunderscore}{\kern0pt}uholds}\ \isavar{Ty}\ \isavar{TyEq}\ \isavar{El}\ \isavar{ElEq}\ \isavar{Mor}\ \isavar{J}}%
}%
\SNIP{Hybrids-Paper-Statements:context:gms-xpi+1-0}{%
\isakeywordONE{context}\isamarkupfalse%
\ gms{\isacharunderscore}{\kern0pt}xpi%
}%
\SNIP{Hybrids-Paper-Statements:thm:gms-dT-Pi+1-0}{%
\isakeywordONE{thm}\isamarkupfalse%
\ gms{\isacharunderscore}{\kern0pt}dT{\isacharunderscore}{\kern0pt}Pi%
\isanewline%
}%
\SNIP{Hybrids-Paper-Statements:thm:gms-dT-Pi+1-1}{%
\isa{\isaconst{gms{\isacharunderscore}{\kern0pt}xpi}\ \isavar{sC}\ \isavar{sT}\ \isavar{sTE}\ \isavar{sE}\ \isavar{sEE}\ \isavar{sExt}\ \isavar{sEmp}\ \isavar{stT}\ \isavar{stO}\ \isavar{sVr}\ \isavar{jsT}\ \isavar{jsO}\ \isavar{jV}\ \isavar{jlT}\ \isavar{jlO}\ \isavar{jiT}\ \isavar{jiO}\ \isavar{ji{\isadigit{2}}O}\ \isavar{eT}\ \isavar{eO}\ \isavar{jPi}\ \isavar{jLam}\ \isavar{jApp}\ \isavar{tPi}\ \isavar{tLam}\ \isavar{tApp}\ {\isasymLongrightarrow}\ \isaconst{gms{\isacharunderscore}{\kern0pt}psig{\isachardot}{\kern0pt}gms{\isacharunderscore}{\kern0pt}dT}\ \isavar{stT}\ \isavar{eT}\ \isavar{{\isasymtau}}\ {\isacharparenleft}{\kern0pt}\isavar{jPi}\ \isavar{A}\ \isavar{B}{\isacharparenright}{\kern0pt}\ {\isacharequal}{\kern0pt}\ \isavar{tPi}\ {\isacharparenleft}{\kern0pt}\isaconst{gms{\isacharunderscore}{\kern0pt}psig{\isachardot}{\kern0pt}gms{\isacharunderscore}{\kern0pt}dT}\ \isavar{stT}\ \isavar{eT}\ \isavar{{\isasymtau}}\ \isavar{A}{\isacharparenright}{\kern0pt}\ {\isacharparenleft}{\kern0pt}\isaconst{gms{\isacharunderscore}{\kern0pt}psig{\isachardot}{\kern0pt}gms{\isacharunderscore}{\kern0pt}dT}\ \isavar{stT}\ \isavar{eT}\ {\isacharparenleft}{\kern0pt}\isaconst{gms{\isacharunderscore}{\kern0pt}tgt{\isachardot}{\kern0pt}gms{\isacharunderscore}{\kern0pt}sup}\ \isavar{stO}\ \isavar{sVr}\ \isavar{{\isasymtau}}{\isacharparenright}{\kern0pt}\ \isavar{B}{\isacharparenright}{\kern0pt}}%
}%
\SNIP{Hybrids-Paper-Statements:thm:gms-i-appE+1-0}{%
\isakeywordONE{thm}\isamarkupfalse%
\ gms{\isacharunderscore}{\kern0pt}i{\isacharunderscore}{\kern0pt}appE%
\isanewline%
}%
\SNIP{Hybrids-Paper-Statements:thm:gms-i-appE+1-1}{%
\isa{{\isasymlbrakk}\isaconst{gms{\isacharunderscore}{\kern0pt}xpi}\ \isavar{sC}\ \isavar{sT}\ \isavar{sTE}\ \isavar{sE}\ \isavar{sEE}\ \isavar{sExt}\ \isavar{sEmp}\ \isavar{stT}\ \isavar{stO}\ \isavar{sVr}\ \isavar{jsT}\ \isavar{jsO}\ \isavar{jV}\ \isavar{jlT}\ \isavar{jlO}\ \isavar{jiT}\ \isavar{jiO}\ \isavar{ji{\isadigit{2}}O}\ \isavar{eT}\ \isavar{eO}\ \isavar{jPi}\ \isavar{jLam}\ \isavar{jApp}\ \isavar{tPi}\ \isavar{tLam}\ \isavar{tApp}{\isacharsemicolon}{\kern0pt}\ \isaconst{gms{\isacharunderscore}{\kern0pt}psig{\isachardot}{\kern0pt}gms{\isacharunderscore}{\kern0pt}iTy}\ \isavar{sC}\ \isavar{sT}\ \isavar{sTE}\ \isavar{sE}\ \isavar{sEE}\ \isavar{stT}\ \isavar{eT}\ {\isacharparenleft}{\kern0pt}\isavar{A}\ {\isacharhash}{\kern0pt}\ \isavar{{\isasymGamma}}{\isacharparenright}{\kern0pt}\ \isavar{B}{\isacharsemicolon}{\kern0pt}\ \isaconst{gms{\isacharunderscore}{\kern0pt}psig{\isachardot}{\kern0pt}gms{\isacharunderscore}{\kern0pt}iEl}\ \isavar{sC}\ \isavar{sT}\ \isavar{sTE}\ \isavar{sE}\ \isavar{sEE}\ \isavar{stT}\ \isavar{stO}\ \isavar{eT}\ \isavar{eO}\ \isavar{{\isasymGamma}}\ \isavar{f}\ {\isacharparenleft}{\kern0pt}\isavar{jPi}\ \isavar{A}\ \isavar{B}{\isacharparenright}{\kern0pt}{\isacharsemicolon}{\kern0pt}\ \isaconst{gms{\isacharunderscore}{\kern0pt}psig{\isachardot}{\kern0pt}gms{\isacharunderscore}{\kern0pt}iEl}\ \isavar{sC}\ \isavar{sT}\ \isavar{sTE}\ \isavar{sE}\ \isavar{sEE}\ \isavar{stT}\ \isavar{stO}\ \isavar{eT}\ \isavar{eO}\ \isavar{{\isasymGamma}}\ \isavar{a}\ \isavar{A}{\isasymrbrakk}\ {\isasymLongrightarrow}\ \isaconst{gms{\isacharunderscore}{\kern0pt}psig{\isachardot}{\kern0pt}gms{\isacharunderscore}{\kern0pt}iEl}\ \isavar{sC}\ \isavar{sT}\ \isavar{sTE}\ \isavar{sE}\ \isavar{sEE}\ \isavar{stT}\ \isavar{stO}\ \isavar{eT}\ \isavar{eO}\ \isavar{{\isasymGamma}}\ {\isacharparenleft}{\kern0pt}\isavar{jApp}\ \isavar{f}\ \isavar{a}{\isacharparenright}{\kern0pt}\ {\isacharparenleft}{\kern0pt}\isavar{jiT}\ \isavar{a}\ \isavar{B}{\isacharparenright}{\kern0pt}}%
}%
\SNIP{Hybrids-Paper-Statements:thm:gms-i-beta+1-0}{%
\isakeywordONE{thm}\isamarkupfalse%
\ gms{\isacharunderscore}{\kern0pt}i{\isacharunderscore}{\kern0pt}beta%
\isanewline%
}%
\SNIP{Hybrids-Paper-Statements:thm:gms-i-beta+1-1}{%
\isa{{\isasymlbrakk}\isaconst{gms{\isacharunderscore}{\kern0pt}xpi}\ \isavar{sC}\ \isavar{sT}\ \isavar{sTE}\ \isavar{sE}\ \isavar{sEE}\ \isavar{sExt}\ \isavar{sEmp}\ \isavar{stT}\ \isavar{stO}\ \isavar{sVr}\ \isavar{jsT}\ \isavar{jsO}\ \isavar{jV}\ \isavar{jlT}\ \isavar{jlO}\ \isavar{jiT}\ \isavar{jiO}\ \isavar{ji{\isadigit{2}}O}\ \isavar{eT}\ \isavar{eO}\ \isavar{jPi}\ \isavar{jLam}\ \isavar{jApp}\ \isavar{tPi}\ \isavar{tLam}\ \isavar{tApp}{\isacharsemicolon}{\kern0pt}\ \isaconst{gms{\isacharunderscore}{\kern0pt}psig{\isachardot}{\kern0pt}gms{\isacharunderscore}{\kern0pt}iTy}\ \isavar{sC}\ \isavar{sT}\ \isavar{sTE}\ \isavar{sE}\ \isavar{sEE}\ \isavar{stT}\ \isavar{eT}\ {\isacharparenleft}{\kern0pt}\isavar{A}\ {\isacharhash}{\kern0pt}\ \isavar{{\isasymGamma}}{\isacharparenright}{\kern0pt}\ \isavar{B}{\isacharsemicolon}{\kern0pt}\ \isaconst{gms{\isacharunderscore}{\kern0pt}psig{\isachardot}{\kern0pt}gms{\isacharunderscore}{\kern0pt}iEl}\ \isavar{sC}\ \isavar{sT}\ \isavar{sTE}\ \isavar{sE}\ \isavar{sEE}\ \isavar{stT}\ \isavar{stO}\ \isavar{eT}\ \isavar{eO}\ {\isacharparenleft}{\kern0pt}\isavar{A}\ {\isacharhash}{\kern0pt}\ \isavar{{\isasymGamma}}{\isacharparenright}{\kern0pt}\ \isavar{b}\ \isavar{B}{\isacharsemicolon}{\kern0pt}\ \isaconst{gms{\isacharunderscore}{\kern0pt}psig{\isachardot}{\kern0pt}gms{\isacharunderscore}{\kern0pt}iEl}\ \isavar{sC}\ \isavar{sT}\ \isavar{sTE}\ \isavar{sE}\ \isavar{sEE}\ \isavar{stT}\ \isavar{stO}\ \isavar{eT}\ \isavar{eO}\ \isavar{{\isasymGamma}}\ \isavar{a}\ \isavar{A}{\isasymrbrakk}\ {\isasymLongrightarrow}\ \isaconst{gms{\isacharunderscore}{\kern0pt}psig{\isachardot}{\kern0pt}gms{\isacharunderscore}{\kern0pt}iElEq}\ \isavar{sC}\ \isavar{sT}\ \isavar{sTE}\ \isavar{sE}\ \isavar{sEE}\ \isavar{stT}\ \isavar{stO}\ \isavar{eT}\ \isavar{eO}\ \isavar{{\isasymGamma}}\ {\isacharparenleft}{\kern0pt}\isavar{jApp}\ {\isacharparenleft}{\kern0pt}\isavar{jLam}\ \isavar{A}\ \isavar{b}{\isacharparenright}{\kern0pt}\ \isavar{a}{\isacharparenright}{\kern0pt}\ {\isacharparenleft}{\kern0pt}\isavar{jiO}\ \isavar{a}\ \isavar{b}{\isacharparenright}{\kern0pt}\ {\isacharparenleft}{\kern0pt}\isavar{jiT}\ \isavar{a}\ \isavar{B}{\isacharparenright}{\kern0pt}}%
}%
\SNIP{Hybrids-Paper-Statements:thm:s-appE+2-0}{%
\isakeywordONE{thm}\isamarkupfalse%
\ s{\isacharunderscore}{\kern0pt}appE%
\isanewline%
}%
\SNIP{Hybrids-Paper-Statements:thm:s-appE+2-1}{%
\isa{{\isasymlbrakk}\isaconst{gms{\isacharunderscore}{\kern0pt}xpi}\ \isavar{sC}\ \isavar{sT}\ \isavar{sTE}\ \isavar{sE}\ \isavar{sEE}\ \isavar{sExt}\ \isavar{sEmp}\ \isavar{stT}\ \isavar{stO}\ \isavar{sVr}\ \isavar{jsT}\ \isavar{jsO}\ \isavar{jV}\ \isavar{jlT}\ \isavar{jlO}\ \isavar{jiT}\ \isavar{jiO}\ \isavar{ji{\isadigit{2}}O}\ \isavar{eT}\ \isavar{eO}\ \isavar{jPi}\ \isavar{jLam}\ \isavar{jApp}\ \isavar{tPi}\ \isavar{tLam}\ \isavar{tApp}{\isacharsemicolon}{\kern0pt}\ \isavar{sE}\ \isavar{{\isasymDelta}}\ \isavar{w}\ {\isacharparenleft}{\kern0pt}\isavar{tPi}\ \isavar{X}\ \isavar{Y}{\isacharparenright}{\kern0pt}{\isacharsemicolon}{\kern0pt}\ \isavar{sE}\ \isavar{{\isasymDelta}}\ \isavar{x}\ \isavar{X}{\isacharsemicolon}{\kern0pt}\ \isavar{sT}\ \isavar{{\isasymDelta}}\ {\isacharparenleft}{\kern0pt}\isavar{stT}\ {\isacharparenleft}{\kern0pt}\isaconst{case{\isacharunderscore}{\kern0pt}nat}\ \isavar{x}\ \isavar{sVr}{\isacharparenright}{\kern0pt}\ \isavar{Y}{\isacharparenright}{\kern0pt}{\isasymrbrakk}\ {\isasymLongrightarrow}\ \isavar{sE}\ \isavar{{\isasymDelta}}\ {\isacharparenleft}{\kern0pt}\isavar{tApp}\ \isavar{w}\ \isavar{x}{\isacharparenright}{\kern0pt}\ {\isacharparenleft}{\kern0pt}\isavar{stT}\ {\isacharparenleft}{\kern0pt}\isaconst{case{\isacharunderscore}{\kern0pt}nat}\ \isavar{x}\ \isavar{sVr}{\isacharparenright}{\kern0pt}\ \isavar{Y}{\isacharparenright}{\kern0pt}}%
}%
\SNIP{Hybrids-Paper-Statements:thm:s-appEq+2-0}{%
\isakeywordONE{thm}\isamarkupfalse%
\ s{\isacharunderscore}{\kern0pt}appEq%
\isanewline%
}%
\SNIP{Hybrids-Paper-Statements:thm:s-appEq+2-1}{%
\isa{{\isasymlbrakk}\isaconst{gms{\isacharunderscore}{\kern0pt}xpi}\ \isavar{sC}\ \isavar{sT}\ \isavar{sTE}\ \isavar{sE}\ \isavar{sEE}\ \isavar{sExt}\ \isavar{sEmp}\ \isavar{stT}\ \isavar{stO}\ \isavar{sVr}\ \isavar{jsT}\ \isavar{jsO}\ \isavar{jV}\ \isavar{jlT}\ \isavar{jlO}\ \isavar{jiT}\ \isavar{jiO}\ \isavar{ji{\isadigit{2}}O}\ \isavar{eT}\ \isavar{eO}\ \isavar{jPi}\ \isavar{jLam}\ \isavar{jApp}\ \isavar{tPi}\ \isavar{tLam}\ \isavar{tApp}{\isacharsemicolon}{\kern0pt}\ \isavar{sEE}\ \isavar{{\isasymDelta}}\ \isavar{w}\ \isavar{w{\isacharprime}{\kern0pt}}\ {\isacharparenleft}{\kern0pt}\isavar{tPi}\ \isavar{X}\ \isavar{Y}{\isacharparenright}{\kern0pt}{\isacharsemicolon}{\kern0pt}\ \isavar{sEE}\ \isavar{{\isasymDelta}}\ \isavar{x}\ \isavar{x{\isacharprime}{\kern0pt}}\ \isavar{X}{\isacharsemicolon}{\kern0pt}\ \isavar{sT}\ \isavar{{\isasymDelta}}\ {\isacharparenleft}{\kern0pt}\isavar{stT}\ {\isacharparenleft}{\kern0pt}\isaconst{case{\isacharunderscore}{\kern0pt}nat}\ \isavar{x}\ \isavar{sVr}{\isacharparenright}{\kern0pt}\ \isavar{Y}{\isacharparenright}{\kern0pt}{\isasymrbrakk}\ {\isasymLongrightarrow}\ \isavar{sEE}\ \isavar{{\isasymDelta}}\ {\isacharparenleft}{\kern0pt}\isavar{tApp}\ \isavar{w}\ \isavar{x}{\isacharparenright}{\kern0pt}\ {\isacharparenleft}{\kern0pt}\isavar{tApp}\ \isavar{w{\isacharprime}{\kern0pt}}\ \isavar{x{\isacharprime}{\kern0pt}}{\isacharparenright}{\kern0pt}\ {\isacharparenleft}{\kern0pt}\isavar{stT}\ {\isacharparenleft}{\kern0pt}\isaconst{case{\isacharunderscore}{\kern0pt}nat}\ \isavar{x}\ \isavar{sVr}{\isacharparenright}{\kern0pt}\ \isavar{Y}{\isacharparenright}{\kern0pt}}%
}%
\SNIP{Hybrids-Paper-Statements:thm:s-beta+2-0}{%
\isakeywordONE{thm}\isamarkupfalse%
\ s{\isacharunderscore}{\kern0pt}beta%
\isanewline%
}%
\SNIP{Hybrids-Paper-Statements:thm:s-beta+2-1}{%
\isa{{\isasymlbrakk}\isaconst{gms{\isacharunderscore}{\kern0pt}xpi}\ \isavar{sC}\ \isavar{sT}\ \isavar{sTE}\ \isavar{sE}\ \isavar{sEE}\ \isavar{sExt}\ \isavar{sEmp}\ \isavar{stT}\ \isavar{stO}\ \isavar{sVr}\ \isavar{jsT}\ \isavar{jsO}\ \isavar{jV}\ \isavar{jlT}\ \isavar{jlO}\ \isavar{jiT}\ \isavar{jiO}\ \isavar{ji{\isadigit{2}}O}\ \isavar{eT}\ \isavar{eO}\ \isavar{jPi}\ \isavar{jLam}\ \isavar{jApp}\ \isavar{tPi}\ \isavar{tLam}\ \isavar{tApp}{\isacharsemicolon}{\kern0pt}\ \isavar{sE}\ \isavar{{\isasymDelta}}\ \isavar{x}\ \isavar{X}{\isacharsemicolon}{\kern0pt}\ \isavar{sE}\ {\isacharparenleft}{\kern0pt}\isavar{sExt}\ \isavar{X}\ \isavar{{\isasymDelta}}{\isacharparenright}{\kern0pt}\ \isavar{y}\ \isavar{Y}{\isacharsemicolon}{\kern0pt}\ \isavar{sT}\ \isavar{{\isasymDelta}}\ {\isacharparenleft}{\kern0pt}\isavar{stT}\ {\isacharparenleft}{\kern0pt}\isaconst{case{\isacharunderscore}{\kern0pt}nat}\ \isavar{x}\ \isavar{sVr}{\isacharparenright}{\kern0pt}\ \isavar{Y}{\isacharparenright}{\kern0pt}{\isasymrbrakk}\ {\isasymLongrightarrow}\ \isavar{sEE}\ \isavar{{\isasymDelta}}\ {\isacharparenleft}{\kern0pt}\isavar{tApp}\ {\isacharparenleft}{\kern0pt}\isavar{tLam}\ \isavar{y}{\isacharparenright}{\kern0pt}\ \isavar{x}{\isacharparenright}{\kern0pt}\ {\isacharparenleft}{\kern0pt}\isavar{stO}\ {\isacharparenleft}{\kern0pt}\isaconst{case{\isacharunderscore}{\kern0pt}nat}\ \isavar{x}\ \isavar{sVr}{\isacharparenright}{\kern0pt}\ \isavar{y}{\isacharparenright}{\kern0pt}\ {\isacharparenleft}{\kern0pt}\isavar{stT}\ {\isacharparenleft}{\kern0pt}\isaconst{case{\isacharunderscore}{\kern0pt}nat}\ \isavar{x}\ \isavar{sVr}{\isacharparenright}{\kern0pt}\ \isavar{Y}{\isacharparenright}{\kern0pt}}%
}%
\SNIP{Hybrids-Paper-Statements:context:gms-xpiG+1-0}{%
\isakeywordONE{context}\isamarkupfalse%
\ gms{\isacharunderscore}{\kern0pt}xpiG%
}%
\SNIP{Hybrids-Paper-Statements:thm:gms-g-appE+1-0}{%
\isakeywordONE{thm}\isamarkupfalse%
\ gms{\isacharunderscore}{\kern0pt}g{\isacharunderscore}{\kern0pt}appE%
\isanewline%
}%
\SNIP{Hybrids-Paper-Statements:thm:gms-g-appE+1-1}{%
\isa{{\isasymlbrakk}\isaconst{gms{\isacharunderscore}{\kern0pt}xpiG}\ \isavar{sC}\ \isavar{sT}\ \isavar{sTE}\ \isavar{sE}\ \isavar{sEE}\ \isavar{sExt}\ \isavar{sEmp}\ \isavar{stT}\ \isavar{stO}\ \isavar{sVr}\ \isavar{jsT}\ \isavar{jsO}\ \isavar{jV}\ \isavar{jlT}\ \isavar{jlO}\ \isavar{jiT}\ \isavar{jiO}\ \isavar{ji{\isadigit{2}}O}\ \isavar{eT}\ \isavar{eO}\ \isavar{jPi}\ \isavar{jLam}\ \isavar{jApp}\ \isavar{tPi}\ \isavar{tLam}\ \isavar{tApp}\ \isavar{tAdm}\ \isavar{jAdm}{\isacharsemicolon}{\kern0pt}\ \isaconst{gms{\isacharunderscore}{\kern0pt}psig{\isachardot}{\kern0pt}gms{\isacharunderscore}{\kern0pt}iTy}\ \isavar{sC}\ \isavar{sT}\ \isavar{sTE}\ \isavar{sE}\ \isavar{sEE}\ \isavar{stT}\ \isavar{eT}\ {\isacharparenleft}{\kern0pt}\isavar{A}\ {\isacharhash}{\kern0pt}\ \isavar{{\isasymGamma}}{\isacharparenright}{\kern0pt}\ \isavar{B}{\isacharsemicolon}{\kern0pt}\ \isaconst{gms{\isacharunderscore}{\kern0pt}psig{\isachardot}{\kern0pt}gms{\isacharunderscore}{\kern0pt}iEl}\ \isavar{sC}\ \isavar{sT}\ \isavar{sTE}\ \isavar{sE}\ \isavar{sEE}\ \isavar{stT}\ \isavar{stO}\ \isavar{eT}\ \isavar{eO}\ \isavar{{\isasymGamma}}\ \isavar{f}\ {\isacharparenleft}{\kern0pt}\isavar{jPi}\ \isavar{A}\ \isavar{B}{\isacharparenright}{\kern0pt}{\isacharsemicolon}{\kern0pt}\ \isaconst{gms{\isacharunderscore}{\kern0pt}psig{\isachardot}{\kern0pt}gms{\isacharunderscore}{\kern0pt}iEl}\ \isavar{sC}\ \isavar{sT}\ \isavar{sTE}\ \isavar{sE}\ \isavar{sEE}\ \isavar{stT}\ \isavar{stO}\ \isavar{eT}\ \isavar{eO}\ \isavar{{\isasymGamma}}\ \isavar{a}\ \isavar{A}{\isasymrbrakk}\ {\isasymLongrightarrow}\ \isaconst{gms{\isacharunderscore}{\kern0pt}psig{\isachardot}{\kern0pt}gms{\isacharunderscore}{\kern0pt}iEl}\ \isavar{sC}\ \isavar{sT}\ \isavar{sTE}\ \isavar{sE}\ \isavar{sEE}\ \isavar{stT}\ \isavar{stO}\ \isavar{eT}\ \isavar{eO}\ \isavar{{\isasymGamma}}\ {\isacharparenleft}{\kern0pt}\isavar{jApp}\ \isavar{f}\ \isavar{a}{\isacharparenright}{\kern0pt}\ {\isacharparenleft}{\kern0pt}\isavar{jiT}\ \isavar{a}\ \isavar{B}{\isacharparenright}{\kern0pt}}%
}%
\SNIP{Hybrids-Paper-Statements:thm:gms-g-appEq+1-0}{%
\isakeywordONE{thm}\isamarkupfalse%
\ gms{\isacharunderscore}{\kern0pt}g{\isacharunderscore}{\kern0pt}appEq%
\isanewline%
}%
\SNIP{Hybrids-Paper-Statements:thm:gms-g-appEq+1-1}{%
\isa{{\isasymlbrakk}\isaconst{gms{\isacharunderscore}{\kern0pt}xpiG}\ \isavar{sC}\ \isavar{sT}\ \isavar{sTE}\ \isavar{sE}\ \isavar{sEE}\ \isavar{sExt}\ \isavar{sEmp}\ \isavar{stT}\ \isavar{stO}\ \isavar{sVr}\ \isavar{jsT}\ \isavar{jsO}\ \isavar{jV}\ \isavar{jlT}\ \isavar{jlO}\ \isavar{jiT}\ \isavar{jiO}\ \isavar{ji{\isadigit{2}}O}\ \isavar{eT}\ \isavar{eO}\ \isavar{jPi}\ \isavar{jLam}\ \isavar{jApp}\ \isavar{tPi}\ \isavar{tLam}\ \isavar{tApp}\ \isavar{tAdm}\ \isavar{jAdm}{\isacharsemicolon}{\kern0pt}\ \isaconst{gms{\isacharunderscore}{\kern0pt}psig{\isachardot}{\kern0pt}gms{\isacharunderscore}{\kern0pt}iTy}\ \isavar{sC}\ \isavar{sT}\ \isavar{sTE}\ \isavar{sE}\ \isavar{sEE}\ \isavar{stT}\ \isavar{eT}\ {\isacharparenleft}{\kern0pt}\isavar{A}\ {\isacharhash}{\kern0pt}\ \isavar{{\isasymGamma}}{\isacharparenright}{\kern0pt}\ \isavar{B}{\isacharsemicolon}{\kern0pt}\ \isaconst{gms{\isacharunderscore}{\kern0pt}psig{\isachardot}{\kern0pt}gms{\isacharunderscore}{\kern0pt}iElEq}\ \isavar{sC}\ \isavar{sT}\ \isavar{sTE}\ \isavar{sE}\ \isavar{sEE}\ \isavar{stT}\ \isavar{stO}\ \isavar{eT}\ \isavar{eO}\ \isavar{{\isasymGamma}}\ \isavar{f}\ \isavar{f{\isacharprime}{\kern0pt}}\ {\isacharparenleft}{\kern0pt}\isavar{jPi}\ \isavar{A}\ \isavar{B}{\isacharparenright}{\kern0pt}{\isacharsemicolon}{\kern0pt}\ \isaconst{gms{\isacharunderscore}{\kern0pt}psig{\isachardot}{\kern0pt}gms{\isacharunderscore}{\kern0pt}iElEq}\ \isavar{sC}\ \isavar{sT}\ \isavar{sTE}\ \isavar{sE}\ \isavar{sEE}\ \isavar{stT}\ \isavar{stO}\ \isavar{eT}\ \isavar{eO}\ \isavar{{\isasymGamma}}\ \isavar{a}\ \isavar{a{\isacharprime}{\kern0pt}}\ \isavar{A}{\isasymrbrakk}\ {\isasymLongrightarrow}\ \isaconst{gms{\isacharunderscore}{\kern0pt}psig{\isachardot}{\kern0pt}gms{\isacharunderscore}{\kern0pt}iElEq}\ \isavar{sC}\ \isavar{sT}\ \isavar{sTE}\ \isavar{sE}\ \isavar{sEE}\ \isavar{stT}\ \isavar{stO}\ \isavar{eT}\ \isavar{eO}\ \isavar{{\isasymGamma}}\ {\isacharparenleft}{\kern0pt}\isavar{jApp}\ \isavar{f}\ \isavar{a}{\isacharparenright}{\kern0pt}\ {\isacharparenleft}{\kern0pt}\isavar{jApp}\ \isavar{f{\isacharprime}{\kern0pt}}\ \isavar{a{\isacharprime}{\kern0pt}}{\isacharparenright}{\kern0pt}\ {\isacharparenleft}{\kern0pt}\isavar{jiT}\ \isavar{a}\ \isavar{B}{\isacharparenright}{\kern0pt}}%
}%
\SNIP{Hybrids-Paper-Statements:thm:xg-j-adm+1-0}{%
\isakeywordONE{thm}\isamarkupfalse%
\ xg{\isacharunderscore}{\kern0pt}j{\isacharunderscore}{\kern0pt}adm%
\isanewline%
}%
\SNIP{Hybrids-Paper-Statements:thm:xg-j-adm+1-1}{%
\isa{{\isasymlbrakk}\isaconst{gms{\isacharunderscore}{\kern0pt}xpiG}\ \isavar{sC}\ \isavar{sT}\ \isavar{sTE}\ \isavar{sE}\ \isavar{sEE}\ \isavar{sExt}\ \isavar{sEmp}\ \isavar{stT}\ \isavar{stO}\ \isavar{sVr}\ \isavar{jsT}\ \isavar{jsO}\ \isavar{jV}\ \isavar{jlT}\ \isavar{jlO}\ \isavar{jiT}\ \isavar{jiO}\ \isavar{ji{\isadigit{2}}O}\ \isavar{eT}\ \isavar{eO}\ \isavar{jPi}\ \isavar{jLam}\ \isavar{jApp}\ \isavar{tPi}\ \isavar{tLam}\ \isavar{tApp}\ \isavar{tAdm}\ \isavar{jAdm}{\isacharsemicolon}{\kern0pt}\ \isavar{jAdm}\ \isavar{A}{\isasymrbrakk}\ {\isasymLongrightarrow}\ \isavar{tAdm}\ {\isacharparenleft}{\kern0pt}\isavar{stT}\ \isavar{{\isasymtau}}\ {\isacharparenleft}{\kern0pt}\isavar{eT}\ \isavar{A}{\isacharparenright}{\kern0pt}{\isacharparenright}{\kern0pt}}%
}%
\SNIP{Hybrids-Paper-Statements:context:gmt-ufall+1-0}{%
\isakeywordONE{context}\isamarkupfalse%
\ gmt{\isacharunderscore}{\kern0pt}ufall%
}%
\SNIP{Hybrids-Paper-Statements:thm:gmt-01-base+1-0}{%
\isakeywordONE{thm}\isamarkupfalse%
\ gmt{\isacharunderscore}{\kern0pt}{\isadigit{0}}{\isadigit{1}}{\isacharunderscore}{\kern0pt}base%
\isanewline%
}%
\SNIP{Hybrids-Paper-Statements:thm:gmt-01-base+1-1}{%
\isa{{\isasymlbrakk}\isaconst{gmt{\isacharunderscore}{\kern0pt}ufall}\ \isavar{sS}\ \isavar{sEq}\ \isavar{sMem}\ \isavar{sAll}\ \isavar{W}\ \isavar{HS}\ \isavar{ent}\ \isavar{gPi}\ \isavar{gSig}\ \isavar{gPlus}\ \isavar{gId}\ \isavar{gFin}\ \isavar{gNat}\ \isavar{gLam}\ \isavar{gApp}\ \isavar{gPair}\ \isavar{gSpl}\ \isavar{gInl}\ \isavar{gInr}\ \isavar{gCase}\ \isavar{gRefl}\ \isavar{gFinEl}\ \isavar{gFinRec}\ \isavar{gZero}\ \isavar{gSuc}\ \isavar{gRec}\ \isavar{gBase}\ \isavar{gU}\ \isavar{gUk}\ \isavar{nb}{\isacharsemicolon}{\kern0pt}\ \isaconst{gmt{\isacharunderscore}{\kern0pt}der}\ \isavar{nb}\ {\isacharparenleft}{\kern0pt}\isaconst{gmtJElEq}\ {\isacharbrackleft}{\kern0pt}{\isacharbrackright}{\kern0pt}\ \isaconst{gmtZero}\ {\isacharparenleft}{\kern0pt}\isaconst{gmtSuc}\ \isaconst{gmtZero}{\isacharparenright}{\kern0pt}\ \isaconst{gmtNat}{\isacharparenright}{\kern0pt}{\isacharsemicolon}{\kern0pt}\ \isaconst{wfcW}\ \isavar{W}\ \isavar{gBase}{\isasymrbrakk}\ {\isasymLongrightarrow}\ \isavar{ent}\ \isavar{gBase}\ {\isacharparenleft}{\kern0pt}\isavar{sEq}\ \isavar{gZero}\ {\isacharparenleft}{\kern0pt}\isavar{gSuc}\ \isavar{gZero}{\isacharparenright}{\kern0pt}{\isacharparenright}{\kern0pt}}%
}%
\SNIP{Hybrids-Paper-Statements:thm:gmt-interp+1-0}{%
\isakeywordONE{thm}\isamarkupfalse%
\ gmt{\isacharunderscore}{\kern0pt}interp%
\isanewline%
}%
\SNIP{Hybrids-Paper-Statements:thm:gmt-interp+1-1}{%
\isa{{\isasymlbrakk}\isaconst{gmt{\isacharunderscore}{\kern0pt}ufall}\ \isavar{sS}\ \isavar{sEq}\ \isavar{sMem}\ \isavar{sAll}\ \isavar{W}\ \isavar{HS}\ \isavar{ent}\ \isavar{gPi}\ \isavar{gSig}\ \isavar{gPlus}\ \isavar{gId}\ \isavar{gFin}\ \isavar{gNat}\ \isavar{gLam}\ \isavar{gApp}\ \isavar{gPair}\ \isavar{gSpl}\ \isavar{gInl}\ \isavar{gInr}\ \isavar{gCase}\ \isavar{gRefl}\ \isavar{gFinEl}\ \isavar{gFinRec}\ \isavar{gZero}\ \isavar{gSuc}\ \isavar{gRec}\ \isavar{gBase}\ \isavar{gU}\ \isavar{gUk}\ \isavar{nb}{\isacharsemicolon}{\kern0pt}\ \isaconst{gmt{\isacharunderscore}{\kern0pt}derF}\ \isavar{nb}\ \isavar{F}\ \isavar{J}{\isasymrbrakk}\ {\isasymLongrightarrow}\ \isaconst{gmt{\isacharunderscore}{\kern0pt}rules{\isacharunderscore}{\kern0pt}fin{\isachardot}{\kern0pt}gmt{\isacharunderscore}{\kern0pt}holds}\ {\isacharparenleft}{\kern0pt}\isaconst{gml{\isacharunderscore}{\kern0pt}jsig{\isachardot}{\kern0pt}gml{\isacharunderscore}{\kern0pt}Ty}\ \isavar{sS}\ \isavar{sMem}\ \isavar{W}\ \isavar{ent}\ {\isacharparenleft}{\kern0pt}\isaconst{gmt{\isacharunderscore}{\kern0pt}fsig{\isachardot}{\kern0pt}gmt{\isacharunderscore}{\kern0pt}cT}\ \isavar{gPi}\ \isavar{gSig}\ \isavar{gPlus}\ \isavar{gId}\ \isavar{gFin}\ \isavar{gNat}\ \isavar{gLam}\ \isavar{gApp}\ \isavar{gPair}\ \isavar{gSpl}\ \isavar{gInl}\ \isavar{gInr}\ \isavar{gCase}\ \isavar{gRefl}\ \isavar{gFinEl}\ \isavar{gFinRec}\ \isavar{gZero}\ \isavar{gSuc}\ \isavar{gRec}\ \isavar{gUk}{\isacharparenright}{\kern0pt}\ \isavar{gU}\ \isavar{gBase}{\isacharparenright}{\kern0pt}\ {\isacharparenleft}{\kern0pt}\isaconst{gml{\isacharunderscore}{\kern0pt}jsig{\isachardot}{\kern0pt}gml{\isacharunderscore}{\kern0pt}TyEq}\ \isavar{sS}\ \isavar{sEq}\ \isavar{sMem}\ \isavar{W}\ \isavar{ent}\ {\isacharparenleft}{\kern0pt}\isaconst{gmt{\isacharunderscore}{\kern0pt}fsig{\isachardot}{\kern0pt}gmt{\isacharunderscore}{\kern0pt}cT}\ \isavar{gPi}\ \isavar{gSig}\ \isavar{gPlus}\ \isavar{gId}\ \isavar{gFin}\ \isavar{gNat}\ \isavar{gLam}\ \isavar{gApp}\ \isavar{gPair}\ \isavar{gSpl}\ \isavar{gInl}\ \isavar{gInr}\ \isavar{gCase}\ \isavar{gRefl}\ \isavar{gFinEl}\ \isavar{gFinRec}\ \isavar{gZero}\ \isavar{gSuc}\ \isavar{gRec}\ \isavar{gUk}{\isacharparenright}{\kern0pt}\ \isavar{gU}\ \isavar{gBase}{\isacharparenright}{\kern0pt}\ {\isacharparenleft}{\kern0pt}\isaconst{gml{\isacharunderscore}{\kern0pt}jsig{\isachardot}{\kern0pt}gml{\isacharunderscore}{\kern0pt}El}\ \isavar{sS}\ \isavar{sMem}\ \isavar{W}\ \isavar{ent}\ {\isacharparenleft}{\kern0pt}\isaconst{gmt{\isacharunderscore}{\kern0pt}fsig{\isachardot}{\kern0pt}gmt{\isacharunderscore}{\kern0pt}cT}\ \isavar{gPi}\ \isavar{gSig}\ \isavar{gPlus}\ \isavar{gId}\ \isavar{gFin}\ \isavar{gNat}\ \isavar{gLam}\ \isavar{gApp}\ \isavar{gPair}\ \isavar{gSpl}\ \isavar{gInl}\ \isavar{gInr}\ \isavar{gCase}\ \isavar{gRefl}\ \isavar{gFinEl}\ \isavar{gFinRec}\ \isavar{gZero}\ \isavar{gSuc}\ \isavar{gRec}\ \isavar{gUk}{\isacharparenright}{\kern0pt}\ {\isacharparenleft}{\kern0pt}\isaconst{gmt{\isacharunderscore}{\kern0pt}fsig{\isachardot}{\kern0pt}gmt{\isacharunderscore}{\kern0pt}cO}\ \isavar{gPi}\ \isavar{gSig}\ \isavar{gPlus}\ \isavar{gId}\ \isavar{gFin}\ \isavar{gNat}\ \isavar{gLam}\ \isavar{gApp}\ \isavar{gPair}\ \isavar{gSpl}\ \isavar{gInl}\ \isavar{gInr}\ \isavar{gCase}\ \isavar{gRefl}\ \isavar{gFinEl}\ \isavar{gFinRec}\ \isavar{gZero}\ \isavar{gSuc}\ \isavar{gRec}\ \isavar{gUk}{\isacharparenright}{\kern0pt}\ \isavar{gU}\ \isavar{gBase}{\isacharparenright}{\kern0pt}\ {\isacharparenleft}{\kern0pt}\isaconst{gml{\isacharunderscore}{\kern0pt}jsig{\isachardot}{\kern0pt}gml{\isacharunderscore}{\kern0pt}ElEq}\ \isavar{sS}\ \isavar{sEq}\ \isavar{sMem}\ \isavar{W}\ \isavar{ent}\ {\isacharparenleft}{\kern0pt}\isaconst{gmt{\isacharunderscore}{\kern0pt}fsig{\isachardot}{\kern0pt}gmt{\isacharunderscore}{\kern0pt}cT}\ \isavar{gPi}\ \isavar{gSig}\ \isavar{gPlus}\ \isavar{gId}\ \isavar{gFin}\ \isavar{gNat}\ \isavar{gLam}\ \isavar{gApp}\ \isavar{gPair}\ \isavar{gSpl}\ \isavar{gInl}\ \isavar{gInr}\ \isavar{gCase}\ \isavar{gRefl}\ \isavar{gFinEl}\ \isavar{gFinRec}\ \isavar{gZero}\ \isavar{gSuc}\ \isavar{gRec}\ \isavar{gUk}{\isacharparenright}{\kern0pt}\ {\isacharparenleft}{\kern0pt}\isaconst{gmt{\isacharunderscore}{\kern0pt}fsig{\isachardot}{\kern0pt}gmt{\isacharunderscore}{\kern0pt}cO}\ \isavar{gPi}\ \isavar{gSig}\ \isavar{gPlus}\ \isavar{gId}\ \isavar{gFin}\ \isavar{gNat}\ \isavar{gLam}\ \isavar{gApp}\ \isavar{gPair}\ \isavar{gSpl}\ \isavar{gInl}\ \isavar{gInr}\ \isavar{gCase}\ \isavar{gRefl}\ \isavar{gFinEl}\ \isavar{gFinRec}\ \isavar{gZero}\ \isavar{gSuc}\ \isavar{gRec}\ \isavar{gUk}{\isacharparenright}{\kern0pt}\ \isavar{gU}\ \isavar{gBase}{\isacharparenright}{\kern0pt}\ {\isacharparenleft}{\kern0pt}\isaconst{gml{\isacharunderscore}{\kern0pt}jsig{\isachardot}{\kern0pt}gml{\isacharunderscore}{\kern0pt}Mor}\ \isavar{sS}\ \isavar{sMem}\ \isavar{W}\ \isavar{ent}\ {\isacharparenleft}{\kern0pt}\isaconst{gmt{\isacharunderscore}{\kern0pt}fsig{\isachardot}{\kern0pt}gmt{\isacharunderscore}{\kern0pt}cT}\ \isavar{gPi}\ \isavar{gSig}\ \isavar{gPlus}\ \isavar{gId}\ \isavar{gFin}\ \isavar{gNat}\ \isavar{gLam}\ \isavar{gApp}\ \isavar{gPair}\ \isavar{gSpl}\ \isavar{gInl}\ \isavar{gInr}\ \isavar{gCase}\ \isavar{gRefl}\ \isavar{gFinEl}\ \isavar{gFinRec}\ \isavar{gZero}\ \isavar{gSuc}\ \isavar{gRec}\ \isavar{gUk}{\isacharparenright}{\kern0pt}\ {\isacharparenleft}{\kern0pt}\isaconst{gmt{\isacharunderscore}{\kern0pt}fsig{\isachardot}{\kern0pt}gmt{\isacharunderscore}{\kern0pt}cO}\ \isavar{gPi}\ \isavar{gSig}\ \isavar{gPlus}\ \isavar{gId}\ \isavar{gFin}\ \isavar{gNat}\ \isavar{gLam}\ \isavar{gApp}\ \isavar{gPair}\ \isavar{gSpl}\ \isavar{gInl}\ \isavar{gInr}\ \isavar{gCase}\ \isavar{gRefl}\ \isavar{gFinEl}\ \isavar{gFinRec}\ \isavar{gZero}\ \isavar{gSuc}\ \isavar{gRec}\ \isavar{gUk}{\isacharparenright}{\kern0pt}\ \isavar{gU}\ \isavar{gBase}{\isacharparenright}{\kern0pt}\ \isavar{J}}%
}%
\SNIP{Hybrids-Paper-Statements:context:gmt-fu+1-0}{%
\isakeywordONE{context}\isamarkupfalse%
\ gmt{\isacharunderscore}{\kern0pt}fu%
}%
\SNIP{Hybrids-Paper-Statements:thm:gmt-a-cum+1-0}{%
\isakeywordONE{thm}\isamarkupfalse%
\ gmt{\isacharunderscore}{\kern0pt}a{\isacharunderscore}{\kern0pt}cum%
\isanewline%
}%
\SNIP{Hybrids-Paper-Statements:thm:gmt-a-cum+1-1}{%
\isa{{\isasymlbrakk}\isaconst{gmt{\isacharunderscore}{\kern0pt}fu}\ \isavar{sS}\ \isavar{sEq}\ \isavar{sMem}\ \isavar{sAll}\ \isavar{W}\ \isavar{HS}\ \isavar{ent}\ \isavar{gPi}\ \isavar{gSig}\ \isavar{gPlus}\ \isavar{gId}\ \isavar{gFin}\ \isavar{gNat}\ \isavar{gLam}\ \isavar{gApp}\ \isavar{gPair}\ \isavar{gSpl}\ \isavar{gInl}\ \isavar{gInr}\ \isavar{gCase}\ \isavar{gRefl}\ \isavar{gFinEl}\ \isavar{gFinRec}\ \isavar{gZero}\ \isavar{gSuc}\ \isavar{gRec}\ \isavar{gBase}\ \isavar{gU}\ \isavar{gUk}\ \isavar{nb}{\isacharsemicolon}{\kern0pt}\ \isavar{l{\isacharprime}{\kern0pt}}\ {\isacharless}{\kern0pt}\ \isavar{l}{\isacharsemicolon}{\kern0pt}\ \isaconst{enat}\ \isavar{l}\ {\isacharless}{\kern0pt}\ \isavar{nb}{\isacharsemicolon}{\kern0pt}\ \isaconst{wfcW}\ \isavar{W}\ \isavar{{\isasymDelta}}{\isacharsemicolon}{\kern0pt}\ {\isasymAnd}\isabound{{\isasymphi}}{\isachardot}{\kern0pt}\ \isavar{ent}\ \isavar{gBase}\ \isabound{{\isasymphi}}\ {\isasymLongrightarrow}\ \isavar{ent}\ \isavar{{\isasymDelta}}\ \isabound{{\isasymphi}}{\isacharsemicolon}{\kern0pt}\ \isavar{ent}\ \isavar{{\isasymDelta}}\ {\isacharparenleft}{\kern0pt}\isavar{sMem}\ \isavar{a}\ {\isacharparenleft}{\kern0pt}\isavar{gUk}\ \isavar{l{\isacharprime}{\kern0pt}}\ \isavar{gU}{\isacharparenright}{\kern0pt}{\isacharparenright}{\kern0pt}{\isasymrbrakk}\ {\isasymLongrightarrow}\ \isavar{ent}\ \isavar{{\isasymDelta}}\ {\isacharparenleft}{\kern0pt}\isavar{sMem}\ \isavar{a}\ {\isacharparenleft}{\kern0pt}\isavar{gUk}\ \isavar{l}\ \isavar{gU}{\isacharparenright}{\kern0pt}{\isacharparenright}{\kern0pt}}%
}%
\SNIP{Hybrids-Paper-Statements:thm:gmt-a-mem+1-0}{%
\isakeywordONE{thm}\isamarkupfalse%
\ gmt{\isacharunderscore}{\kern0pt}a{\isacharunderscore}{\kern0pt}mem%
\isanewline%
}%
\SNIP{Hybrids-Paper-Statements:thm:gmt-a-mem+1-1}{%
\isa{{\isasymlbrakk}\isaconst{gmt{\isacharunderscore}{\kern0pt}fu}\ \isavar{sS}\ \isavar{sEq}\ \isavar{sMem}\ \isavar{sAll}\ \isavar{W}\ \isavar{HS}\ \isavar{ent}\ \isavar{gPi}\ \isavar{gSig}\ \isavar{gPlus}\ \isavar{gId}\ \isavar{gFin}\ \isavar{gNat}\ \isavar{gLam}\ \isavar{gApp}\ \isavar{gPair}\ \isavar{gSpl}\ \isavar{gInl}\ \isavar{gInr}\ \isavar{gCase}\ \isavar{gRefl}\ \isavar{gFinEl}\ \isavar{gFinRec}\ \isavar{gZero}\ \isavar{gSuc}\ \isavar{gRec}\ \isavar{gBase}\ \isavar{gU}\ \isavar{gUk}\ \isavar{nb}{\isacharsemicolon}{\kern0pt}\ \isavar{l{\isacharprime}{\kern0pt}}\ {\isacharless}{\kern0pt}\ \isavar{l}{\isacharsemicolon}{\kern0pt}\ \isaconst{enat}\ \isavar{l}\ {\isacharless}{\kern0pt}\ \isavar{nb}{\isacharsemicolon}{\kern0pt}\ \isaconst{wfcW}\ \isavar{W}\ \isavar{{\isasymDelta}}{\isacharsemicolon}{\kern0pt}\ {\isasymAnd}\isabound{{\isasymphi}}{\isachardot}{\kern0pt}\ \isavar{ent}\ \isavar{gBase}\ \isabound{{\isasymphi}}\ {\isasymLongrightarrow}\ \isavar{ent}\ \isavar{{\isasymDelta}}\ \isabound{{\isasymphi}}{\isasymrbrakk}\ {\isasymLongrightarrow}\ \isavar{ent}\ \isavar{{\isasymDelta}}\ {\isacharparenleft}{\kern0pt}\isavar{sMem}\ {\isacharparenleft}{\kern0pt}\isavar{gUk}\ \isavar{l{\isacharprime}{\kern0pt}}\ \isavar{gU}{\isacharparenright}{\kern0pt}\ {\isacharparenleft}{\kern0pt}\isavar{gUk}\ \isavar{l}\ \isavar{gU}{\isacharparenright}{\kern0pt}{\isacharparenright}{\kern0pt}}%
}%
\SNIP{Hybrids-Paper-Statements:context:gmt-ufall-fin+1-0}{%
\isakeywordONE{context}\isamarkupfalse%
\ gmt{\isacharunderscore}{\kern0pt}ufall{\isacharunderscore}{\kern0pt}fin%
}%
\SNIP{Hybrids-Paper-Statements:thm:gmt-fin0-base+1-0}{%
\isakeywordONE{thm}\isamarkupfalse%
\ gmt{\isacharunderscore}{\kern0pt}fin{\isadigit{0}}{\isacharunderscore}{\kern0pt}base%
\isanewline%
}%
\SNIP{Hybrids-Paper-Statements:thm:gmt-fin0-base+1-1}{%
\isa{{\isasymlbrakk}\isaconst{gmt{\isacharunderscore}{\kern0pt}ufall{\isacharunderscore}{\kern0pt}fin}\ \isavar{sS}\ \isavar{sEq}\ \isavar{sMem}\ \isavar{sAll}\ \isavar{W}\ \isavar{HS}\ \isavar{ent}\ \isavar{gPi}\ \isavar{gSig}\ \isavar{gPlus}\ \isavar{gId}\ \isavar{gFin}\ \isavar{gNat}\ \isavar{gLam}\ \isavar{gApp}\ \isavar{gPair}\ \isavar{gSpl}\ \isavar{gInl}\ \isavar{gInr}\ \isavar{gCase}\ \isavar{gRefl}\ \isavar{gFinEl}\ \isavar{gFinRec}\ \isavar{gZero}\ \isavar{gSuc}\ \isavar{gRec}\ \isavar{gBase}\ \isavar{gU}\ \isavar{gUk}\ \isavar{nb}{\isacharsemicolon}{\kern0pt}\ \isaconst{gmt{\isacharunderscore}{\kern0pt}der{\isacharunderscore}{\kern0pt}fin}\ \isavar{nb}\ {\isacharparenleft}{\kern0pt}\isaconst{gmtJEl}\ {\isacharbrackleft}{\kern0pt}{\isacharbrackright}{\kern0pt}\ \isavar{c}\ {\isacharparenleft}{\kern0pt}\isaconst{gmtFin}\ {\isadigit{0}}{\isacharparenright}{\kern0pt}{\isacharparenright}{\kern0pt}{\isacharsemicolon}{\kern0pt}\ \isaconst{wfcW}\ \isavar{W}\ \isavar{gBase}{\isasymrbrakk}\ {\isasymLongrightarrow}\ {\isasymexists}\isabound{t}{\isachardot}{\kern0pt}\ \isavar{ent}\ \isavar{gBase}\ {\isacharparenleft}{\kern0pt}\isavar{sMem}\ \isabound{t}\ {\isacharparenleft}{\kern0pt}\isavar{gFin}\ {\isadigit{0}}{\isacharparenright}{\kern0pt}{\isacharparenright}{\kern0pt}}%
}%
\SNIP{Hybrids-Paper-Statements:context:gzw-foundA+1-0}{%
\isakeywordONE{context}\isamarkupfalse%
\ gzw{\isacharunderscore}{\kern0pt}foundA%
}%
\SNIP{Hybrids-Paper-Statements:thm:gmt-no-self-mem+1-0}{%
\isakeywordONE{thm}\isamarkupfalse%
\ gmt{\isacharunderscore}{\kern0pt}no{\isacharunderscore}{\kern0pt}self{\isacharunderscore}{\kern0pt}mem%
\isanewline%
}%
\SNIP{Hybrids-Paper-Statements:thm:gmt-no-self-mem+1-1}{%
\isa{\isaconst{gzw{\isacharunderscore}{\kern0pt}foundA}\ \isavar{mem}\ \isavar{memp}\ \isavar{mpair}\ \isavar{muni}\ \isavar{mpow}\ \isavar{mrep}\ \isavar{msep}\ \isavar{momg}\ \isavar{mch}\ \isavar{gzh}\ \isavar{gzv}\ {\isasymLongrightarrow}\ {\isasymnot}\ \isavar{mem}\ \isavar{x}\ \isavar{x}}%
}%
\SNIP{Hybrids-Paper-Statements:context:gmt-otow+1-0}{%
\isakeywordONE{context}\isamarkupfalse%
\ gmt{\isacharunderscore}{\kern0pt}otow%
}%
\SNIP{Hybrids-Paper-Statements:thm:gmt-open-absurd+1-0}{%
\isakeywordONE{thm}\isamarkupfalse%
\ gmt{\isacharunderscore}{\kern0pt}open{\isacharunderscore}{\kern0pt}absurd%
\isanewline%
}%
\SNIP{Hybrids-Paper-Statements:thm:gmt-open-absurd+1-1}{%
\isa{{\isasymlbrakk}\isaconst{gmt{\isacharunderscore}{\kern0pt}otow}\ \isavar{sS}\ \isavar{sEq}\ \isavar{sMem}\ \isavar{sAll}\ \isavar{W}\ \isavar{HS}\ \isavar{ent}\ \isavar{sEmp}\ \isavar{sPair}\ \isavar{sUni}\ \isavar{sPow}\ \isavar{sSep}\ \isavar{sRep}\ \isavar{sOmg}\ \isavar{n}\ \isavar{Ub}\ \isavar{{\isasymDelta}{\isadigit{0}}{\isachardot}{\kern0pt}{\isadigit{0}}}{\isacharsemicolon}{\kern0pt}\ \isaconst{gmt{\isacharunderscore}{\kern0pt}der}\ {\isacharparenleft}{\kern0pt}\isaconst{enat}\ \isavar{n}{\isacharparenright}{\kern0pt}\ {\isacharparenleft}{\kern0pt}\isaconst{gmtJEl}\ {\isacharbrackleft}{\kern0pt}{\isacharbrackright}{\kern0pt}\ \isavar{c}\ {\isacharparenleft}{\kern0pt}\isaconst{gmtFin}\ {\isadigit{0}}{\isacharparenright}{\kern0pt}{\isacharparenright}{\kern0pt}{\isacharsemicolon}{\kern0pt}\ \isavar{W}\ \isavar{G}{\isasymrbrakk}\ {\isasymLongrightarrow}\ \isavar{ent}\ \isavar{{\isasymDelta}{\isadigit{0}}{\isachardot}{\kern0pt}{\isadigit{0}}}\ \isavar{G}\isasep\isanewline%
}%
\SNIP{Hybrids-Paper-Statements:thm:gmt-open-absurd+1-2}{%
{\isasymlbrakk}\isaconst{gmt{\isacharunderscore}{\kern0pt}otow}\ \isavar{sS}\ \isavar{sEq}\ \isavar{sMem}\ \isavar{sAll}\ \isavar{W}\ \isavar{HS}\ \isavar{ent}\ \isavar{sEmp}\ \isavar{sPair}\ \isavar{sUni}\ \isavar{sPow}\ \isavar{sSep}\ \isavar{sRep}\ \isavar{sOmg}\ \isavar{n}\ \isavar{Ub}\ \isavar{{\isasymDelta}{\isadigit{0}}{\isachardot}{\kern0pt}{\isadigit{0}}}{\isacharsemicolon}{\kern0pt}\ \isaconst{gmt{\isacharunderscore}{\kern0pt}der}\ {\isacharparenleft}{\kern0pt}\isaconst{enat}\ \isavar{n}{\isacharparenright}{\kern0pt}\ {\isacharparenleft}{\kern0pt}\isaconst{gmtJElEq}\ {\isacharbrackleft}{\kern0pt}{\isacharbrackright}{\kern0pt}\ \isaconst{gmtZero}\ {\isacharparenleft}{\kern0pt}\isaconst{gmtSuc}\ \isaconst{gmtZero}{\isacharparenright}{\kern0pt}\ \isaconst{gmtNat}{\isacharparenright}{\kern0pt}{\isacharsemicolon}{\kern0pt}\ \isavar{W}\ \isavar{G}{\isasymrbrakk}\ {\isasymLongrightarrow}\ \isavar{ent}\ \isavar{{\isasymDelta}{\isadigit{0}}{\isachardot}{\kern0pt}{\isadigit{0}}}\ \isavar{G}}%
}%
\SNIP{Hybrids-Paper-Statements:context:gmt-otowF+1-0}{%
\isakeywordONE{context}\isamarkupfalse%
\ gmt{\isacharunderscore}{\kern0pt}otowF%
}%
\SNIP{Hybrids-Paper-Statements:thm:gmt-ot-a-cum+1-0}{%
\isakeywordONE{thm}\isamarkupfalse%
\ gmt{\isacharunderscore}{\kern0pt}ot{\isacharunderscore}{\kern0pt}a{\isacharunderscore}{\kern0pt}cum%
\isanewline%
}%
\SNIP{Hybrids-Paper-Statements:thm:gmt-ot-a-cum+1-1}{%
\isa{{\isasymlbrakk}\isaconst{gmt{\isacharunderscore}{\kern0pt}otowF}\ \isavar{sS}\ \isavar{sEq}\ \isavar{sMem}\ \isavar{sAll}\ \isavar{W}\ \isavar{HS}\ \isavar{ent}\ \isavar{sEmp}\ \isavar{sPair}\ \isavar{sUni}\ \isavar{sPow}\ \isavar{sSep}\ \isavar{sRep}\ \isavar{n}\ \isavar{Ub}\ \isavar{{\isasymDelta}{\isadigit{0}}{\isachardot}{\kern0pt}{\isadigit{0}}}{\isacharsemicolon}{\kern0pt}\ \isavar{l{\isacharprime}{\kern0pt}}\ {\isacharless}{\kern0pt}\ \isavar{l}{\isacharsemicolon}{\kern0pt}\ \isaconst{enat}\ \isavar{l}\ {\isacharless}{\kern0pt}\ \isaconst{enat}\ \isavar{n}{\isacharsemicolon}{\kern0pt}\ \isaconst{wfcW}\ \isavar{W}\ \isavar{{\isasymDelta}}{\isacharsemicolon}{\kern0pt}\ {\isasymAnd}\isabound{{\isasymphi}}{\isachardot}{\kern0pt}\ \isavar{ent}\ \isavar{{\isasymDelta}{\isadigit{0}}{\isachardot}{\kern0pt}{\isadigit{0}}}\ \isabound{{\isasymphi}}\ {\isasymLongrightarrow}\ \isavar{ent}\ \isavar{{\isasymDelta}}\ \isabound{{\isasymphi}}{\isacharsemicolon}{\kern0pt}\ \isavar{ent}\ \isavar{{\isasymDelta}}\ {\isacharparenleft}{\kern0pt}\isavar{sMem}\ \isavar{a}\ {\isacharparenleft}{\kern0pt}\isaconst{gml{\isacharunderscore}{\kern0pt}pib{\isachardot}{\kern0pt}gmt{\isacharunderscore}{\kern0pt}prj}\ \isavar{sEq}\ \isavar{sMem}\ \isavar{sPair}\ \isavar{sUni}\ \isavar{sSep}\ \isavar{l{\isacharprime}{\kern0pt}}\ {\isacharparenleft}{\kern0pt}\isaconst{gml{\isacharunderscore}{\kern0pt}pib{\isachardot}{\kern0pt}gmt{\isacharunderscore}{\kern0pt}tup}\ \isavar{sEmp}\ \isavar{sPair}\ {\isacharparenleft}{\kern0pt}\isaconst{map}\ \isavar{Ub}\ {\isacharbrackleft}{\kern0pt}{\isadigit{0}}{\isachardot}{\kern0pt}{\isachardot}{\kern0pt}{\isacharless}{\kern0pt}\isavar{n}{\isacharbrackright}{\kern0pt}{\isacharparenright}{\kern0pt}{\isacharparenright}{\kern0pt}{\isacharparenright}{\kern0pt}{\isacharparenright}{\kern0pt}{\isasymrbrakk}\ {\isasymLongrightarrow}\ \isavar{ent}\ \isavar{{\isasymDelta}}\ {\isacharparenleft}{\kern0pt}\isavar{sMem}\ \isavar{a}\ {\isacharparenleft}{\kern0pt}\isaconst{gml{\isacharunderscore}{\kern0pt}pib{\isachardot}{\kern0pt}gmt{\isacharunderscore}{\kern0pt}prj}\ \isavar{sEq}\ \isavar{sMem}\ \isavar{sPair}\ \isavar{sUni}\ \isavar{sSep}\ \isavar{l}\ {\isacharparenleft}{\kern0pt}\isaconst{gml{\isacharunderscore}{\kern0pt}pib{\isachardot}{\kern0pt}gmt{\isacharunderscore}{\kern0pt}tup}\ \isavar{sEmp}\ \isavar{sPair}\ {\isacharparenleft}{\kern0pt}\isaconst{map}\ \isavar{Ub}\ {\isacharbrackleft}{\kern0pt}{\isadigit{0}}{\isachardot}{\kern0pt}{\isachardot}{\kern0pt}{\isacharless}{\kern0pt}\isavar{n}{\isacharbrackright}{\kern0pt}{\isacharparenright}{\kern0pt}{\isacharparenright}{\kern0pt}{\isacharparenright}{\kern0pt}{\isacharparenright}{\kern0pt}}%
}%
\SNIP{Hybrids-Paper-Statements:thm:gmt-ot-a-mem+1-0}{%
\isakeywordONE{thm}\isamarkupfalse%
\ gmt{\isacharunderscore}{\kern0pt}ot{\isacharunderscore}{\kern0pt}a{\isacharunderscore}{\kern0pt}mem%
\isanewline%
}%
\SNIP{Hybrids-Paper-Statements:thm:gmt-ot-a-mem+1-1}{%
\isa{{\isasymlbrakk}\isaconst{gmt{\isacharunderscore}{\kern0pt}otowF}\ \isavar{sS}\ \isavar{sEq}\ \isavar{sMem}\ \isavar{sAll}\ \isavar{W}\ \isavar{HS}\ \isavar{ent}\ \isavar{sEmp}\ \isavar{sPair}\ \isavar{sUni}\ \isavar{sPow}\ \isavar{sSep}\ \isavar{sRep}\ \isavar{n}\ \isavar{Ub}\ \isavar{{\isasymDelta}{\isadigit{0}}{\isachardot}{\kern0pt}{\isadigit{0}}}{\isacharsemicolon}{\kern0pt}\ \isavar{j}\ {\isacharless}{\kern0pt}\ \isavar{k}{\isacharsemicolon}{\kern0pt}\ \isaconst{enat}\ \isavar{k}\ {\isacharless}{\kern0pt}\ \isaconst{enat}\ \isavar{n}{\isacharsemicolon}{\kern0pt}\ \isaconst{wfcW}\ \isavar{W}\ \isavar{{\isasymDelta}}{\isacharsemicolon}{\kern0pt}\ {\isasymAnd}\isabound{{\isasymphi}}{\isachardot}{\kern0pt}\ \isavar{ent}\ \isavar{{\isasymDelta}{\isadigit{0}}{\isachardot}{\kern0pt}{\isadigit{0}}}\ \isabound{{\isasymphi}}\ {\isasymLongrightarrow}\ \isavar{ent}\ \isavar{{\isasymDelta}}\ \isabound{{\isasymphi}}{\isasymrbrakk}\ {\isasymLongrightarrow}\ \isavar{ent}\ \isavar{{\isasymDelta}}\ {\isacharparenleft}{\kern0pt}\isavar{sMem}\ {\isacharparenleft}{\kern0pt}\isaconst{gml{\isacharunderscore}{\kern0pt}pib{\isachardot}{\kern0pt}gmt{\isacharunderscore}{\kern0pt}prj}\ \isavar{sEq}\ \isavar{sMem}\ \isavar{sPair}\ \isavar{sUni}\ \isavar{sSep}\ \isavar{j}\ {\isacharparenleft}{\kern0pt}\isaconst{gml{\isacharunderscore}{\kern0pt}pib{\isachardot}{\kern0pt}gmt{\isacharunderscore}{\kern0pt}tup}\ \isavar{sEmp}\ \isavar{sPair}\ {\isacharparenleft}{\kern0pt}\isaconst{map}\ \isavar{Ub}\ {\isacharbrackleft}{\kern0pt}{\isadigit{0}}{\isachardot}{\kern0pt}{\isachardot}{\kern0pt}{\isacharless}{\kern0pt}\isavar{n}{\isacharbrackright}{\kern0pt}{\isacharparenright}{\kern0pt}{\isacharparenright}{\kern0pt}{\isacharparenright}{\kern0pt}\ {\isacharparenleft}{\kern0pt}\isaconst{gml{\isacharunderscore}{\kern0pt}pib{\isachardot}{\kern0pt}gmt{\isacharunderscore}{\kern0pt}prj}\ \isavar{sEq}\ \isavar{sMem}\ \isavar{sPair}\ \isavar{sUni}\ \isavar{sSep}\ \isavar{k}\ {\isacharparenleft}{\kern0pt}\isaconst{gml{\isacharunderscore}{\kern0pt}pib{\isachardot}{\kern0pt}gmt{\isacharunderscore}{\kern0pt}tup}\ \isavar{sEmp}\ \isavar{sPair}\ {\isacharparenleft}{\kern0pt}\isaconst{map}\ \isavar{Ub}\ {\isacharbrackleft}{\kern0pt}{\isadigit{0}}{\isachardot}{\kern0pt}{\isachardot}{\kern0pt}{\isacharless}{\kern0pt}\isavar{n}{\isacharbrackright}{\kern0pt}{\isacharparenright}{\kern0pt}{\isacharparenright}{\kern0pt}{\isacharparenright}{\kern0pt}{\isacharparenright}{\kern0pt}}%
}%
\SNIP{Hybrids-Paper-Statements:thm:gmt-ot-eq+1-0}{%
\isakeywordONE{thm}\isamarkupfalse%
\ gmt{\isacharunderscore}{\kern0pt}ot{\isacharunderscore}{\kern0pt}eq%
\isanewline%
}%
\SNIP{Hybrids-Paper-Statements:thm:gmt-ot-eq+1-1}{%
\isa{{\isasymlbrakk}\isaconst{gmt{\isacharunderscore}{\kern0pt}otowF}\ \isavar{sS}\ \isavar{sEq}\ \isavar{sMem}\ \isavar{sAll}\ \isavar{W}\ \isavar{HS}\ \isavar{ent}\ \isavar{sEmp}\ \isavar{sPair}\ \isavar{sUni}\ \isavar{sPow}\ \isavar{sSep}\ \isavar{sRep}\ \isavar{n}\ \isavar{Ub}\ \isavar{{\isasymDelta}{\isadigit{0}}{\isachardot}{\kern0pt}{\isadigit{0}}}{\isacharsemicolon}{\kern0pt}\ \isavar{k}\ {\isacharless}{\kern0pt}\ \isavar{n}{\isacharsemicolon}{\kern0pt}\ \isaconst{wfcW}\ \isavar{W}\ \isavar{{\isasymDelta}}{\isacharsemicolon}{\kern0pt}\ {\isasymAnd}\isabound{{\isasymphi}}{\isachardot}{\kern0pt}\ \isavar{ent}\ \isavar{{\isasymDelta}{\isadigit{0}}{\isachardot}{\kern0pt}{\isadigit{0}}}\ \isabound{{\isasymphi}}\ {\isasymLongrightarrow}\ \isavar{ent}\ \isavar{{\isasymDelta}}\ \isabound{{\isasymphi}}{\isasymrbrakk}\ {\isasymLongrightarrow}\ \isavar{ent}\ \isavar{{\isasymDelta}}\ {\isacharparenleft}{\kern0pt}\isavar{sEq}\ {\isacharparenleft}{\kern0pt}\isaconst{gml{\isacharunderscore}{\kern0pt}pib{\isachardot}{\kern0pt}gmt{\isacharunderscore}{\kern0pt}prj}\ \isavar{sEq}\ \isavar{sMem}\ \isavar{sPair}\ \isavar{sUni}\ \isavar{sSep}\ \isavar{k}\ {\isacharparenleft}{\kern0pt}\isaconst{gml{\isacharunderscore}{\kern0pt}pib{\isachardot}{\kern0pt}gmt{\isacharunderscore}{\kern0pt}tup}\ \isavar{sEmp}\ \isavar{sPair}\ {\isacharparenleft}{\kern0pt}\isaconst{map}\ \isavar{Ub}\ {\isacharbrackleft}{\kern0pt}{\isadigit{0}}{\isachardot}{\kern0pt}{\isachardot}{\kern0pt}{\isacharless}{\kern0pt}\isavar{n}{\isacharbrackright}{\kern0pt}{\isacharparenright}{\kern0pt}{\isacharparenright}{\kern0pt}{\isacharparenright}{\kern0pt}\ {\isacharparenleft}{\kern0pt}\isavar{Ub}\ \isavar{k}{\isacharparenright}{\kern0pt}{\isacharparenright}{\kern0pt}}%
}%
\SNIP{Hybrids-Paper-Statements:context:gmt-rules+1-0}{%
\isakeywordONE{context}\isamarkupfalse%
\ gmt{\isacharunderscore}{\kern0pt}rules%
}%
\SNIP{Hybrids-Paper-Statements:thm:gmt-sound+1-0}{%
\isakeywordONE{thm}\isamarkupfalse%
\ gmt{\isacharunderscore}{\kern0pt}sound%
\isanewline%
}%
\SNIP{Hybrids-Paper-Statements:thm:gmt-sound+1-1}{%
\isa{{\isasymlbrakk}\isaconst{gmt{\isacharunderscore}{\kern0pt}rules}\ \isavar{nb}\ \isavar{Ty}\ \isavar{TyEq}\ \isavar{El}\ \isavar{ElEq}\ \isavar{Mor}{\isacharsemicolon}{\kern0pt}\ \isaconst{gmt{\isacharunderscore}{\kern0pt}derF}\ \isavar{nb}\ \isavar{F}\ \isavar{J}{\isasymrbrakk}\ {\isasymLongrightarrow}\ \isaconst{gmt{\isacharunderscore}{\kern0pt}rules{\isacharunderscore}{\kern0pt}fin{\isachardot}{\kern0pt}gmt{\isacharunderscore}{\kern0pt}holds}\ \isavar{Ty}\ \isavar{TyEq}\ \isavar{El}\ \isavar{ElEq}\ \isavar{Mor}\ \isavar{J}}%
}%
\SNIP{Hybrids-Paper-Statements:context:gpg-rimp-core+1-0}{%
\isakeywordONE{context}\isamarkupfalse%
\ gpg{\isacharunderscore}{\kern0pt}rimp{\isacharunderscore}{\kern0pt}core%
}%
\SNIP{Hybrids-Paper-Statements:thm:gpg-cstep1+1-0}{%
\isakeywordONE{thm}\isamarkupfalse%
\ gpg{\isacharunderscore}{\kern0pt}cstep{\isadigit{1}}%
\isanewline%
}%
\SNIP{Hybrids-Paper-Statements:thm:gpg-cstep1+1-1}{%
\isa{\isaconst{gpg{\isacharunderscore}{\kern0pt}rimp{\isacharunderscore}{\kern0pt}core}\ \isavar{ent}\ \isavar{imp{\isadigit{2}}{\isachardot}{\kern0pt}{\isadigit{0}}}\ {\isasymLongrightarrow}\ \isaconst{hstep}\ {\isacharparenleft}{\kern0pt}\isaconst{gpg{\isacharunderscore}{\kern0pt}rimp{\isacharunderscore}{\kern0pt}core{\isachardot}{\kern0pt}gpg{\isacharunderscore}{\kern0pt}cfix}\ \isavar{imp{\isadigit{2}}{\isachardot}{\kern0pt}{\isadigit{0}}}{\isacharparenright}{\kern0pt}\ {\isacharparenleft}{\kern0pt}{\isacharparenleft}{\kern0pt}\isactrlbold {\isasymlambda}\isavar{imp{\isadigit{2}}{\isachardot}{\kern0pt}{\isadigit{0}}}\ \isactrlbold v\isactrlsub {\isadigit{0}}\ {\isacharparenleft}{\kern0pt}{\isasymupharpoonleft}{\isacharparenleft}{\kern0pt}\isactrlbold {\isadigit{0}}\ \isactrlbold {\isacharequal}{\kern0pt}\ \isactrlbold {\isadigit{1}}{\isacharparenright}{\kern0pt}{\isacharparenright}{\kern0pt}{\isacharparenright}{\kern0pt}\ \isactrlbold {\isasymcdot}\ \isaconst{gpg{\isacharunderscore}{\kern0pt}rimp{\isacharunderscore}{\kern0pt}core{\isachardot}{\kern0pt}gpg{\isacharunderscore}{\kern0pt}cfix}\ \isavar{imp{\isadigit{2}}{\isachardot}{\kern0pt}{\isadigit{0}}}{\isacharparenright}{\kern0pt}}%
}%
\SNIP{Hybrids-Paper-Statements:thm:gpg-cstep2+1-0}{%
\isakeywordONE{thm}\isamarkupfalse%
\ gpg{\isacharunderscore}{\kern0pt}cstep{\isadigit{2}}%
\isanewline%
}%
\SNIP{Hybrids-Paper-Statements:thm:gpg-cstep2+1-1}{%
\isa{\isaconst{gpg{\isacharunderscore}{\kern0pt}rimp{\isacharunderscore}{\kern0pt}core}\ \isavar{ent}\ \isavar{imp{\isadigit{2}}{\isachardot}{\kern0pt}{\isadigit{0}}}\ {\isasymLongrightarrow}\ \isaconst{hstep}\ {\isacharparenleft}{\kern0pt}{\isacharparenleft}{\kern0pt}\isactrlbold {\isasymlambda}\isavar{imp{\isadigit{2}}{\isachardot}{\kern0pt}{\isadigit{0}}}\ \isactrlbold v\isactrlsub {\isadigit{0}}\ {\isacharparenleft}{\kern0pt}{\isasymupharpoonleft}{\isacharparenleft}{\kern0pt}\isactrlbold {\isadigit{0}}\ \isactrlbold {\isacharequal}{\kern0pt}\ \isactrlbold {\isadigit{1}}{\isacharparenright}{\kern0pt}{\isacharparenright}{\kern0pt}{\isacharparenright}{\kern0pt}\ \isactrlbold {\isasymcdot}\ \isaconst{gpg{\isacharunderscore}{\kern0pt}rimp{\isacharunderscore}{\kern0pt}core{\isachardot}{\kern0pt}gpg{\isacharunderscore}{\kern0pt}cfix}\ \isavar{imp{\isadigit{2}}{\isachardot}{\kern0pt}{\isadigit{0}}}{\isacharparenright}{\kern0pt}\ {\isacharparenleft}{\kern0pt}\isavar{imp{\isadigit{2}}{\isachardot}{\kern0pt}{\isadigit{0}}}\ {\isacharparenleft}{\kern0pt}\isaconst{gpg{\isacharunderscore}{\kern0pt}rimp{\isacharunderscore}{\kern0pt}core{\isachardot}{\kern0pt}gpg{\isacharunderscore}{\kern0pt}cfix}\ \isavar{imp{\isadigit{2}}{\isachardot}{\kern0pt}{\isadigit{0}}}{\isacharparenright}{\kern0pt}\ {\isacharparenleft}{\kern0pt}\isactrlbold {\isadigit{0}}\ \isactrlbold {\isacharequal}{\kern0pt}\ \isactrlbold {\isadigit{1}}{\isacharparenright}{\kern0pt}{\isacharparenright}{\kern0pt}}%
}%
\SNIP{Hybrids-Paper-Statements:context:gsem-gfix+1-0}{%
\isakeywordONE{context}\isamarkupfalse%
\ gsem{\isacharunderscore}{\kern0pt}gfix%
}%
\SNIP{Hybrids-Paper-Statements:thm:gfix-step-gowsjt+1-0}{%
\isakeywordONE{thm}\isamarkupfalse%
\ gfix{\isacharunderscore}{\kern0pt}step{\isacharunderscore}{\kern0pt}gowsjt%
\isanewline%
}%
\SNIP{Hybrids-Paper-Statements:thm:gfix-step-gowsjt+1-1}{%
\isa{{\isasymlbrakk}\isaconst{gsem{\isacharunderscore}{\kern0pt}gfix}\ \isavar{S}{\isacharsemicolon}{\kern0pt}\ \isaconst{gfixStep}\ \isavar{P}\ \isavar{H}\ \isavar{c}{\isacharsemicolon}{\kern0pt}\ \isaconst{prf{\isacharunderscore}{\kern0pt}derives{\isachardot}{\kern0pt}valid}\ \isavar{S}\ \isavar{P}{\isacharsemicolon}{\kern0pt}\ {\isasymAnd}\isabound{H{\isacharprime}{\kern0pt}}\ \isabound{c{\isacharprime}{\kern0pt}}{\isachardot}{\kern0pt}\ {\isasymlbrakk}\isavar{P}\ {\isasymC}{\isasymlbrakk}\isabound{H{\isacharprime}{\kern0pt}}\ {\isasymturnstile}\ \isabound{c{\isacharprime}{\kern0pt}}{\isasymrbrakk}{\isacharsemicolon}{\kern0pt}\ \isaconst{wfc}\ \isabound{H{\isacharprime}{\kern0pt}}{\isasymrbrakk}\ {\isasymLongrightarrow}\ \isaconst{gsem{\isachardot}{\kern0pt}gowsjt}\ \isavar{S}\ \isabound{H{\isacharprime}{\kern0pt}}\ \isabound{c{\isacharprime}{\kern0pt}}{\isacharsemicolon}{\kern0pt}\ \isaconst{wfc}\ \isavar{H}{\isasymrbrakk}\ {\isasymLongrightarrow}\ \isaconst{gsem{\isachardot}{\kern0pt}gowsjt}\ \isavar{S}\ \isavar{H}\ \isavar{c}}%
}%
\SNIP{Hybrids-Paper-Statements:context:gtg-pibCh+3-0}{%
\isakeywordONE{context}\isamarkupfalse%
\ gtg{\isacharunderscore}{\kern0pt}pibCh%
}%
\SNIP{Hybrids-Paper-Statements:thm:gtg-ac-CU+1-0}{%
\isakeywordONE{thm}\isamarkupfalse%
\ gtg{\isacharunderscore}{\kern0pt}ac{\isacharunderscore}{\kern0pt}CU%
\isanewline%
}%
\SNIP{Hybrids-Paper-Statements:thm:gtg-ac-CU+1-1}{%
\isa{{\isasymlbrakk}\isaconst{gtg{\isacharunderscore}{\kern0pt}pibCh}\ \isavar{sS}\ \isavar{sEq}\ \isavar{sMem}\ \isavar{sAll}\ \isavar{W}\ \isavar{HS}\ \isavar{ent}\ \isavar{sEmp}\ \isavar{sPair}\ \isavar{sUni}\ \isavar{sPow}\ \isavar{sSep}\ \isavar{sRep}\ \isavar{sCh}{\isacharsemicolon}{\kern0pt}\ \isaconst{wfcW}\ \isavar{W}\ \isavar{{\isasymDelta}}{\isacharsemicolon}{\kern0pt}\ \isavar{ent}\ \isavar{{\isasymDelta}}\ {\isacharparenleft}{\kern0pt}\isavar{sS}\ \isavar{U}{\isacharparenright}{\kern0pt}{\isacharsemicolon}{\kern0pt}\ \isavar{ent}\ \isavar{{\isasymDelta}}\ {\isacharparenleft}{\kern0pt}\isaconst{gset{\isacharunderscore}{\kern0pt}ops{\isachardot}{\kern0pt}gml{\isacharunderscore}{\kern0pt}Univ{\isadigit{0}}}\ \isavar{sEq}\ \isavar{sMem}\ \isavar{sAll}\ \isavar{U}{\isacharparenright}{\kern0pt}{\isacharsemicolon}{\kern0pt}\ \isavar{ent}\ \isavar{{\isasymDelta}}\ {\isacharparenleft}{\kern0pt}\isavar{sS}\ \isavar{F}{\isacharparenright}{\kern0pt}{\isacharsemicolon}{\kern0pt}\ \isavar{ent}\ \isavar{{\isasymDelta}}\ {\isacharparenleft}{\kern0pt}\isavar{sMem}\ \isavar{F}\ \isavar{U}{\isacharparenright}{\kern0pt}{\isacharsemicolon}{\kern0pt}\ \isavar{ent}\ \isavar{{\isasymDelta}}\ {\isacharparenleft}{\kern0pt}\isaconst{gzms}\ {\isacharbrackleft}{\kern0pt}\isavar{F}{\isacharbrackright}{\kern0pt}\ {\isasymdownharpoonleft}\ \isaconst{gset{\isacharunderscore}{\kern0pt}ops{\isachardot}{\kern0pt}gzacH{\isadigit{1}}}\ \isavar{sMem}\ \isavar{sAll}{\isacharparenright}{\kern0pt}{\isasymrbrakk}\ {\isasymLongrightarrow}\ \isavar{ent}\ \isavar{{\isasymDelta}}\ {\isacharparenleft}{\kern0pt}\isavar{sMem}\ {\isacharparenleft}{\kern0pt}\isavar{sRep}\ \isavar{F}\ {\isacharparenleft}{\kern0pt}\isaconst{gsetW{\isacharunderscore}{\kern0pt}choice{\isachardot}{\kern0pt}gzacF}\ \isavar{sMem}\ \isavar{sCh}{\isacharparenright}{\kern0pt}{\isacharparenright}{\kern0pt}\ \isavar{U}{\isacharparenright}{\kern0pt}}%
}%
\SNIP{Hybrids-Paper-Statements:thm:gtg-ac-concl-R+1-0}{%
\isakeywordONE{thm}\isamarkupfalse%
\ gtg{\isacharunderscore}{\kern0pt}ac{\isacharunderscore}{\kern0pt}concl{\isacharunderscore}{\kern0pt}R%
\isanewline%
}%
\SNIP{Hybrids-Paper-Statements:thm:gtg-ac-concl-R+1-1}{%
\isa{{\isasymlbrakk}\isaconst{gtg{\isacharunderscore}{\kern0pt}pibCh}\ \isavar{sS}\ \isavar{sEq}\ \isavar{sMem}\ \isavar{sAll}\ \isavar{W}\ \isavar{HS}\ \isavar{ent}\ \isavar{sEmp}\ \isavar{sPair}\ \isavar{sUni}\ \isavar{sPow}\ \isavar{sSep}\ \isavar{sRep}\ \isavar{sCh}{\isacharsemicolon}{\kern0pt}\ \isaconst{wfcW}\ \isavar{W}\ \isavar{{\isasymDelta}}{\isacharsemicolon}{\kern0pt}\ {\isasymAnd}\isabound{i}{\isachardot}{\kern0pt}\ \isavar{ent}\ \isavar{{\isasymDelta}}\ {\isacharparenleft}{\kern0pt}\isavar{sS}\ {\isacharparenleft}{\kern0pt}\isavar{{\isasymsigma}}\ \isabound{i}{\isacharparenright}{\kern0pt}{\isacharparenright}{\kern0pt}{\isacharsemicolon}{\kern0pt}\ \isavar{{\isasymsigma}}\ \isavar{K}\ {\isacharequal}{\kern0pt}\ \isavar{U}{\isacharsemicolon}{\kern0pt}\ \isavar{ent}\ \isavar{{\isasymDelta}}\ {\isacharparenleft}{\kern0pt}\isaconst{gset{\isacharunderscore}{\kern0pt}ops{\isachardot}{\kern0pt}gml{\isacharunderscore}{\kern0pt}Univ{\isadigit{0}}}\ \isavar{sEq}\ \isavar{sMem}\ \isavar{sAll}\ \isavar{U}{\isacharparenright}{\kern0pt}{\isacharsemicolon}{\kern0pt}\ \isavar{ent}\ \isavar{{\isasymDelta}}\ {\isacharparenleft}{\kern0pt}\isavar{sS}\ \isavar{F}{\isacharparenright}{\kern0pt}{\isacharsemicolon}{\kern0pt}\ \isavar{ent}\ \isavar{{\isasymDelta}}\ {\isacharparenleft}{\kern0pt}\isavar{sMem}\ \isavar{F}\ \isavar{U}{\isacharparenright}{\kern0pt}{\isacharsemicolon}{\kern0pt}\ \isavar{ent}\ \isavar{{\isasymDelta}}\ {\isacharparenleft}{\kern0pt}\isaconst{gzms}\ {\isacharbrackleft}{\kern0pt}\isavar{F}{\isacharbrackright}{\kern0pt}\ {\isasymdownharpoonleft}\ \isaconst{gset{\isacharunderscore}{\kern0pt}ops{\isachardot}{\kern0pt}gzacH{\isadigit{1}}}\ \isavar{sMem}\ \isavar{sAll}{\isacharparenright}{\kern0pt}{\isacharsemicolon}{\kern0pt}\ \isavar{ent}\ \isavar{{\isasymDelta}}\ {\isacharparenleft}{\kern0pt}\isaconst{gzms}\ {\isacharbrackleft}{\kern0pt}\isavar{F}{\isacharbrackright}{\kern0pt}\ {\isasymdownharpoonleft}\ \isaconst{gset{\isacharunderscore}{\kern0pt}ops{\isachardot}{\kern0pt}gzacH{\isadigit{2}}}\ \isavar{sEq}\ \isavar{sMem}\ \isavar{sAll}{\isacharparenright}{\kern0pt}{\isasymrbrakk}\ {\isasymLongrightarrow}\ \isavar{ent}\ \isavar{{\isasymDelta}}\ {\isacharparenleft}{\kern0pt}\isaconst{gset{\isacharunderscore}{\kern0pt}ops{\isachardot}{\kern0pt}gtg{\isacharunderscore}{\kern0pt}R}\ \isavar{sEq}\ \isavar{sMem}\ \isavar{sAll}\ {\isacharparenleft}{\kern0pt}\isaconst{Suc}\ \isavar{K}{\isacharparenright}{\kern0pt}\ {\isacharparenleft}{\kern0pt}\isaconst{case{\isacharunderscore}{\kern0pt}nat}\ \isavar{F}\ \isavar{{\isasymsigma}}{\isacharparenright}{\kern0pt}\ \isaconst{gtg{\isacharunderscore}{\kern0pt}acC}{\isacharparenright}{\kern0pt}}%
}%
\SNIP{Hybrids-Paper-Statements:thm:gtg-ac-h1+1-0}{%
\isakeywordONE{thm}\isamarkupfalse%
\ gtg{\isacharunderscore}{\kern0pt}ac{\isacharunderscore}{\kern0pt}h{\isadigit{1}}%
\isanewline%
}%
\SNIP{Hybrids-Paper-Statements:thm:gtg-ac-h1+1-1}{%
\isa{{\isasymlbrakk}\isaconst{gtg{\isacharunderscore}{\kern0pt}pibCh}\ \isavar{sS}\ \isavar{sEq}\ \isavar{sMem}\ \isavar{sAll}\ \isavar{W}\ \isavar{HS}\ \isavar{ent}\ \isavar{sEmp}\ \isavar{sPair}\ \isavar{sUni}\ \isavar{sPow}\ \isavar{sSep}\ \isavar{sRep}\ \isavar{sCh}{\isacharsemicolon}{\kern0pt}\ \isaconst{wfcW}\ \isavar{W}\ \isavar{{\isasymDelta}}{\isacharsemicolon}{\kern0pt}\ {\isasymAnd}\isabound{i}{\isachardot}{\kern0pt}\ \isavar{ent}\ \isavar{{\isasymDelta}}\ {\isacharparenleft}{\kern0pt}\isavar{sS}\ {\isacharparenleft}{\kern0pt}\isavar{{\isasymsigma}}\ \isabound{i}{\isacharparenright}{\kern0pt}{\isacharparenright}{\kern0pt}{\isacharsemicolon}{\kern0pt}\ \isavar{{\isasymsigma}}\ \isavar{K}\ {\isacharequal}{\kern0pt}\ \isavar{U}{\isacharsemicolon}{\kern0pt}\ \isavar{ent}\ \isavar{{\isasymDelta}}\ {\isacharparenleft}{\kern0pt}\isaconst{gset{\isacharunderscore}{\kern0pt}ops{\isachardot}{\kern0pt}gml{\isacharunderscore}{\kern0pt}Univ{\isadigit{0}}}\ \isavar{sEq}\ \isavar{sMem}\ \isavar{sAll}\ \isavar{U}{\isacharparenright}{\kern0pt}{\isacharsemicolon}{\kern0pt}\ \isavar{ent}\ \isavar{{\isasymDelta}}\ {\isacharparenleft}{\kern0pt}\isavar{sS}\ \isavar{F}{\isacharparenright}{\kern0pt}{\isacharsemicolon}{\kern0pt}\ \isavar{ent}\ \isavar{{\isasymDelta}}\ {\isacharparenleft}{\kern0pt}\isavar{sMem}\ \isavar{F}\ \isavar{U}{\isacharparenright}{\kern0pt}{\isacharsemicolon}{\kern0pt}\ \isavar{ent}\ \isavar{{\isasymDelta}}\ {\isacharparenleft}{\kern0pt}\isaconst{gset{\isacharunderscore}{\kern0pt}ops{\isachardot}{\kern0pt}gtg{\isacharunderscore}{\kern0pt}R}\ \isavar{sEq}\ \isavar{sMem}\ \isavar{sAll}\ {\isacharparenleft}{\kern0pt}\isaconst{Suc}\ \isavar{K}{\isacharparenright}{\kern0pt}\ {\isacharparenleft}{\kern0pt}\isaconst{case{\isacharunderscore}{\kern0pt}nat}\ \isavar{F}\ \isavar{{\isasymsigma}}{\isacharparenright}{\kern0pt}\ \isaconst{gtg{\isacharunderscore}{\kern0pt}acA{\isadigit{1}}}{\isacharparenright}{\kern0pt}{\isasymrbrakk}\ {\isasymLongrightarrow}\ \isavar{ent}\ \isavar{{\isasymDelta}}\ {\isacharparenleft}{\kern0pt}\isaconst{gzms}\ {\isacharbrackleft}{\kern0pt}\isavar{F}{\isacharbrackright}{\kern0pt}\ {\isasymdownharpoonleft}\ \isaconst{gset{\isacharunderscore}{\kern0pt}ops{\isachardot}{\kern0pt}gzacH{\isadigit{1}}}\ \isavar{sMem}\ \isavar{sAll}{\isacharparenright}{\kern0pt}}%
}%
\SNIP{Hybrids-Paper-Statements:thm:gtg-ac-h2+1-0}{%
\isakeywordONE{thm}\isamarkupfalse%
\ gtg{\isacharunderscore}{\kern0pt}ac{\isacharunderscore}{\kern0pt}h{\isadigit{2}}%
\isanewline%
}%
\SNIP{Hybrids-Paper-Statements:thm:gtg-ac-h2+1-1}{%
\isa{{\isasymlbrakk}\isaconst{gtg{\isacharunderscore}{\kern0pt}pibCh}\ \isavar{sS}\ \isavar{sEq}\ \isavar{sMem}\ \isavar{sAll}\ \isavar{W}\ \isavar{HS}\ \isavar{ent}\ \isavar{sEmp}\ \isavar{sPair}\ \isavar{sUni}\ \isavar{sPow}\ \isavar{sSep}\ \isavar{sRep}\ \isavar{sCh}{\isacharsemicolon}{\kern0pt}\ \isaconst{wfcW}\ \isavar{W}\ \isavar{{\isasymDelta}}{\isacharsemicolon}{\kern0pt}\ {\isasymAnd}\isabound{i}{\isachardot}{\kern0pt}\ \isavar{ent}\ \isavar{{\isasymDelta}}\ {\isacharparenleft}{\kern0pt}\isavar{sS}\ {\isacharparenleft}{\kern0pt}\isavar{{\isasymsigma}}\ \isabound{i}{\isacharparenright}{\kern0pt}{\isacharparenright}{\kern0pt}{\isacharsemicolon}{\kern0pt}\ \isavar{{\isasymsigma}}\ \isavar{K}\ {\isacharequal}{\kern0pt}\ \isavar{U}{\isacharsemicolon}{\kern0pt}\ \isavar{ent}\ \isavar{{\isasymDelta}}\ {\isacharparenleft}{\kern0pt}\isaconst{gset{\isacharunderscore}{\kern0pt}ops{\isachardot}{\kern0pt}gml{\isacharunderscore}{\kern0pt}Univ{\isadigit{0}}}\ \isavar{sEq}\ \isavar{sMem}\ \isavar{sAll}\ \isavar{U}{\isacharparenright}{\kern0pt}{\isacharsemicolon}{\kern0pt}\ \isavar{ent}\ \isavar{{\isasymDelta}}\ {\isacharparenleft}{\kern0pt}\isavar{sS}\ \isavar{F}{\isacharparenright}{\kern0pt}{\isacharsemicolon}{\kern0pt}\ \isavar{ent}\ \isavar{{\isasymDelta}}\ {\isacharparenleft}{\kern0pt}\isavar{sMem}\ \isavar{F}\ \isavar{U}{\isacharparenright}{\kern0pt}{\isacharsemicolon}{\kern0pt}\ \isavar{ent}\ \isavar{{\isasymDelta}}\ {\isacharparenleft}{\kern0pt}\isaconst{gset{\isacharunderscore}{\kern0pt}ops{\isachardot}{\kern0pt}gtg{\isacharunderscore}{\kern0pt}R}\ \isavar{sEq}\ \isavar{sMem}\ \isavar{sAll}\ {\isacharparenleft}{\kern0pt}\isaconst{Suc}\ \isavar{K}{\isacharparenright}{\kern0pt}\ {\isacharparenleft}{\kern0pt}\isaconst{case{\isacharunderscore}{\kern0pt}nat}\ \isavar{F}\ \isavar{{\isasymsigma}}{\isacharparenright}{\kern0pt}\ \isaconst{gtg{\isacharunderscore}{\kern0pt}acA{\isadigit{2}}}{\isacharparenright}{\kern0pt}{\isasymrbrakk}\ {\isasymLongrightarrow}\ \isavar{ent}\ \isavar{{\isasymDelta}}\ {\isacharparenleft}{\kern0pt}\isaconst{gzms}\ {\isacharbrackleft}{\kern0pt}\isavar{F}{\isacharbrackright}{\kern0pt}\ {\isasymdownharpoonleft}\ \isaconst{gset{\isacharunderscore}{\kern0pt}ops{\isachardot}{\kern0pt}gzacH{\isadigit{2}}}\ \isavar{sEq}\ \isavar{sMem}\ \isavar{sAll}{\isacharparenright}{\kern0pt}}%
}%
\SNIP{Hybrids-Paper-Statements:context:gtg-modelN+3-0}{%
\isakeywordONE{context}\isamarkupfalse%
\ gtg{\isacharunderscore}{\kern0pt}modelN%
}%
\SNIP{Hybrids-Paper-Statements:thm:gtg-arith-true+1-0}{%
\isakeywordONE{thm}\isamarkupfalse%
\ gtg{\isacharunderscore}{\kern0pt}arith{\isacharunderscore}{\kern0pt}true%
\isanewline%
}%
\SNIP{Hybrids-Paper-Statements:thm:gtg-arith-true+1-1}{%
\isa{{\isasymlbrakk}\isaconst{gtg{\isacharunderscore}{\kern0pt}modelN}\ \isavar{mem}\ \isavar{memp}\ \isavar{mpair}\ \isavar{muni}\ \isavar{mpow}\ \isavar{mrep}\ \isavar{msep}\ \isavar{momg}\ \isavar{mch}\ \isavar{gzh}\ \isavar{gzv}\ \isavar{n}{\isacharsemicolon}{\kern0pt}\ \isaconst{gzf{\isacharunderscore}{\kern0pt}evalO}\ \isavar{mem}\ \isavar{memp}\ \isavar{mpair}\ \isavar{muni}\ \isavar{mpow}\ \isavar{mrep}\ \isavar{msep}\ \isavar{momg}\ \isavar{mch}\ \isavar{gzh}\ \isavar{gzv}{\isacharsemicolon}{\kern0pt}\ \isaconst{gtg{\isacharunderscore}{\kern0pt}le}\ \isavar{lv}\ {\isacharparenleft}{\kern0pt}\isaconst{TwN}\ \isavar{n}{\isacharparenright}{\kern0pt}{\isacharsemicolon}{\kern0pt}\ \isaconst{gtg{\isacharunderscore}{\kern0pt}ent}\ \isavar{gp}\ \isavar{lv}\ {\isacharbraceleft}{\kern0pt}{\isacharbar}{\kern0pt}{\isacharbar}{\kern0pt}{\isacharbraceright}{\kern0pt}\ \isavar{c}{\isacharsemicolon}{\kern0pt}\ \isaconst{wft}\ \isavar{c}{\isacharsemicolon}{\kern0pt}\ \isaconst{Syntax{\isacharunderscore}{\kern0pt}Term{\isachardot}{\kern0pt}closed}\ \isavar{c}{\isasymrbrakk}\ {\isasymLongrightarrow}\ \isaconst{omv}\ \isavar{c}\ {\isasymlbrace}\isaconst{True}{\isasymrbrace}}%
}%
\SNIP{Hybrids-Paper-Statements:thm:gtg-ent-gzJW+1-0}{%
\isakeywordONE{thm}\isamarkupfalse%
\ gtg{\isacharunderscore}{\kern0pt}ent{\isacharunderscore}{\kern0pt}gzJW%
\isanewline%
}%
\SNIP{Hybrids-Paper-Statements:thm:gtg-ent-gzJW+1-1}{%
\isa{{\isasymlbrakk}\isaconst{gtg{\isacharunderscore}{\kern0pt}modelN}\ \isavar{mem}\ \isavar{memp}\ \isavar{mpair}\ \isavar{muni}\ \isavar{mpow}\ \isavar{mrep}\ \isavar{msep}\ \isavar{momg}\ \isavar{mch}\ \isavar{gzh}\ \isavar{gzv}\ \isavar{n}{\isacharsemicolon}{\kern0pt}\ \isaconst{gtg{\isacharunderscore}{\kern0pt}le}\ \isavar{lv}\ {\isacharparenleft}{\kern0pt}\isaconst{TwN}\ \isavar{n}{\isacharparenright}{\kern0pt}{\isacharsemicolon}{\kern0pt}\ \isaconst{gtg{\isacharunderscore}{\kern0pt}ent}\ \isavar{gp}\ \isavar{lv}\ \isavar{{\isasymGamma}}\ \isavar{c}{\isasymrbrakk}\ {\isasymLongrightarrow}\ \isaconst{gzf{\isacharunderscore}{\kern0pt}evalA{\isachardot}{\kern0pt}gzJW}\ \isavar{gzv}\ \isavar{{\isasymGamma}}\ \isavar{c}}%
}%
\SNIP{Hybrids-Paper-Statements:context:gzf-frm+1-0}{%
\isakeywordONE{context}\isamarkupfalse%
\ gzf{\isacharunderscore}{\kern0pt}frm%
}%
\SNIP{Hybrids-Paper-Statements:thm:gtg-chain-top+1-0}{%
\isakeywordONE{thm}\isamarkupfalse%
\ gtg{\isacharunderscore}{\kern0pt}chain{\isacharunderscore}{\kern0pt}top%
\isanewline%
}%
\SNIP{Hybrids-Paper-Statements:thm:gtg-chain-top+1-1}{%
\isa{\isaconst{gtg{\isacharunderscore}{\kern0pt}chain}\ \isavar{mem}\ {\isacharparenleft}{\kern0pt}\isaconst{Suc}\ {\isacharparenleft}{\kern0pt}\isaconst{Suc}\ \isavar{k}{\isacharparenright}{\kern0pt}{\isacharparenright}{\kern0pt}\ {\isasymLongrightarrow}\ {\isasymexists}\isabound{u}{\isachardot}{\kern0pt}\ \isaconst{gzf{\isacharunderscore}{\kern0pt}frm{\isachardot}{\kern0pt}gml{\isacharunderscore}{\kern0pt}psat}\ \isavar{mem}\ {\isacharparenleft}{\kern0pt}{\isasymlambda}{\isacharunderscore}{\kern0pt}{\isachardot}{\kern0pt}\ \isabound{u}{\isacharparenright}{\kern0pt}\ \isaconst{gml{\isacharunderscore}{\kern0pt}uZ}\ \isaconst{True}\ {\isasymand}\ \isaconst{gtg{\isacharunderscore}{\kern0pt}zv}\ {\isacharparenleft}{\kern0pt}{\isasymlambda}\isabound{z}{\isachardot}{\kern0pt}\ \isavar{mem}\ \isabound{z}\ \isabound{u}{\isacharparenright}{\kern0pt}\ \isavar{mem}\ \isavar{{\isasymeta}}\ {\isacharparenleft}{\kern0pt}\isaconst{gtg{\isacharunderscore}{\kern0pt}cT}\ \isavar{k}{\isacharparenright}{\kern0pt}}%
}%
\SNIP{Hybrids-Paper-Statements:thm:gtg-psat-rel+1-0}{%
\isakeywordONE{thm}\isamarkupfalse%
\ gtg{\isacharunderscore}{\kern0pt}psat{\isacharunderscore}{\kern0pt}rel%
\isanewline%
}%
\SNIP{Hybrids-Paper-Statements:thm:gtg-psat-rel+1-1}{%
\isa{\isaconst{zf{\isacharunderscore}{\kern0pt}syntax{\isachardot}{\kern0pt}zz{\isacharunderscore}{\kern0pt}zwf}\ {\isasymlbrace}\isaconst{roNot}{\isasymrbrace}\ {\isasymlbrace}\isaconst{roOr}{\isasymrbrace}\ {\isasymlbrace}\isaconst{roEq}{\isasymrbrace}\ {\isadigit{1}}{\isadigit{0}}\ {\isadigit{1}}{\isadigit{1}}\ \isavar{{\isasymphi}}\ {\isasymLongrightarrow}\ \isaconst{gzf{\isacharunderscore}{\kern0pt}frm{\isachardot}{\kern0pt}gml{\isacharunderscore}{\kern0pt}psat}\ \isavar{mem}\ \isavar{{\isasymeta}}\ {\isacharparenleft}{\kern0pt}\isaconst{gset{\isacharunderscore}{\kern0pt}ops{\isachardot}{\kern0pt}gz{\isacharunderscore}{\kern0pt}tr}\ \isaconst{gzEq}\ \isaconst{gzMem}\ \isaconst{gzAll}\ {\isacharparenleft}{\kern0pt}\isaconst{gtg{\isacharunderscore}{\kern0pt}rz}\ \isavar{k}\ \isavar{{\isasymphi}}{\isacharparenright}{\kern0pt}{\isacharparenright}{\kern0pt}\ \isavar{b}\ {\isacharequal}{\kern0pt}\ {\isacharparenleft}{\kern0pt}\isavar{b}\ {\isacharequal}{\kern0pt}\ \isaconst{gtg{\isacharunderscore}{\kern0pt}zv}\ {\isacharparenleft}{\kern0pt}{\isasymlambda}\isabound{z}{\isachardot}{\kern0pt}\ \isavar{mem}\ \isabound{z}\ {\isacharparenleft}{\kern0pt}\isavar{{\isasymeta}}\ \isavar{k}{\isacharparenright}{\kern0pt}{\isacharparenright}{\kern0pt}\ \isavar{mem}\ \isavar{{\isasymeta}}\ \isavar{{\isasymphi}}{\isacharparenright}{\kern0pt}}%
}%
\SNIP{Hybrids-Paper-Statements:thm:gtg-psat-zv+1-0}{%
\isakeywordONE{thm}\isamarkupfalse%
\ gtg{\isacharunderscore}{\kern0pt}psat{\isacharunderscore}{\kern0pt}zv%
\isanewline%
}%
\SNIP{Hybrids-Paper-Statements:thm:gtg-psat-zv+1-1}{%
\isa{\isaconst{zf{\isacharunderscore}{\kern0pt}syntax{\isachardot}{\kern0pt}zz{\isacharunderscore}{\kern0pt}zwf}\ {\isasymlbrace}\isaconst{roNot}{\isasymrbrace}\ {\isasymlbrace}\isaconst{roOr}{\isasymrbrace}\ {\isasymlbrace}\isaconst{roEq}{\isasymrbrace}\ {\isadigit{1}}{\isadigit{0}}\ {\isadigit{1}}{\isadigit{1}}\ \isavar{{\isasymphi}}\ {\isasymLongrightarrow}\ \isaconst{gzf{\isacharunderscore}{\kern0pt}frm{\isachardot}{\kern0pt}gml{\isacharunderscore}{\kern0pt}psat}\ \isavar{mem}\ \isavar{{\isasymeta}}\ {\isacharparenleft}{\kern0pt}\isaconst{gset{\isacharunderscore}{\kern0pt}ops{\isachardot}{\kern0pt}gz{\isacharunderscore}{\kern0pt}tr}\ \isaconst{gzEq}\ \isaconst{gzMem}\ \isaconst{gzAll}\ \isavar{{\isasymphi}}{\isacharparenright}{\kern0pt}\ \isavar{b}\ {\isacharequal}{\kern0pt}\ {\isacharparenleft}{\kern0pt}\isavar{b}\ {\isacharequal}{\kern0pt}\ \isaconst{gtg{\isacharunderscore}{\kern0pt}zv}\ {\isacharparenleft}{\kern0pt}{\isasymlambda}{\isacharunderscore}{\kern0pt}{\isachardot}{\kern0pt}\ \isaconst{True}{\isacharparenright}{\kern0pt}\ \isavar{mem}\ \isavar{{\isasymeta}}\ \isavar{{\isasymphi}}{\isacharparenright}{\kern0pt}}%
}%
\SNIP{Hybrids-Paper-Statements:context:gsig+3-0}{%
\isakeywordONE{context}\isamarkupfalse%
\ gsig%
}%
\SNIP{Hybrids-Paper-Statements:thm:gtg-cl-wfc+1-0}{%
\isakeywordONE{thm}\isamarkupfalse%
\ gtg{\isacharunderscore}{\kern0pt}cl{\isacharunderscore}{\kern0pt}wfc%
\isanewline%
}%
\SNIP{Hybrids-Paper-Statements:thm:gtg-cl-wfc+1-1}{%
\isa{{\isasymlbrakk}\isaconst{gsig}\ \isavar{W}\ \isavar{HS}{\isacharsemicolon}{\kern0pt}\ \isaconst{gtg{\isacharunderscore}{\kern0pt}cl}\ \isavar{W}\ \isavar{Ax}{\isacharsemicolon}{\kern0pt}\ \isaconst{wfcW}\ \isavar{W}\ \isavar{{\isasymGamma}}{\isasymrbrakk}\ {\isasymLongrightarrow}\ \isaconst{wfcW}\ \isavar{W}\ {\isacharparenleft}{\kern0pt}\isavar{Ax}\ {\isacharbar}{\kern0pt}{\isasymunion}{\isacharbar}{\kern0pt}\ \isavar{{\isasymGamma}}{\isacharparenright}{\kern0pt}}%
}%
\SNIP{Hybrids-Paper-Statements:thm:rim-per-W+1-0}{%
\isakeywordONE{thm}\isamarkupfalse%
\ rim{\isacharunderscore}{\kern0pt}per{\isacharunderscore}{\kern0pt}W%
\isanewline%
}%
\SNIP{Hybrids-Paper-Statements:thm:rim-per-W+1-1}{%
\isa{{\isasymlbrakk}\isaconst{gsig}\ \isavar{W}\ \isavar{HS}{\isacharsemicolon}{\kern0pt}\ {\isasymAnd}\isabound{D}\ \isabound{x}\ \isabound{x{\isacharprime}{\kern0pt}}\ \isabound{w}\ \isabound{es}\ \isabound{b}{\isachardot}{\kern0pt}\ {\isasymlbrakk}\isavar{W}\ \isabound{x}{\isacharsemicolon}{\kern0pt}\ \isavar{W}\ \isabound{x{\isacharprime}{\kern0pt}}{\isacharsemicolon}{\kern0pt}\ \isavar{W}\ \isabound{w}{\isacharsemicolon}{\kern0pt}\ {\isasymforall}\isabound{e}{\isasymin}\isaconst{set}\ \isabound{es}{\isachardot}{\kern0pt}\ \isavar{W}\ \isabound{e}{\isacharsemicolon}{\kern0pt}\ \isavar{W}\ \isabound{b}{\isasymrbrakk}\ {\isasymLongrightarrow}\ \isavar{W}\ {\isacharparenleft}{\kern0pt}\isavar{imp}\ \isabound{D}\ \isabound{x}\ \isabound{x{\isacharprime}{\kern0pt}}\ \isabound{w}\ \isabound{es}\ \isabound{b}{\isacharparenright}{\kern0pt}{\isacharsemicolon}{\kern0pt}\ {\isasymforall}\isabound{e}{\isasymin}\isaconst{set}\ \isavar{{\isasymrho}}{\isachardot}{\kern0pt}\ \isavar{W}\ \isabound{e}{\isacharsemicolon}{\kern0pt}\ \isavar{W}\ \isavar{z}{\isacharsemicolon}{\kern0pt}\ \isavar{W}\ \isavar{z{\isacharprime}{\kern0pt}}{\isasymrbrakk}\ {\isasymLongrightarrow}\ \isavar{W}\ {\isacharparenleft}{\kern0pt}\isaconst{rim{\isacharunderscore}{\kern0pt}per}\ \isavar{imp}\ \isavar{X}\ \isavar{{\isasymtau}}\ \isavar{{\isasymrho}}\ \isavar{z}\ \isavar{z{\isacharprime}{\kern0pt}}{\isacharparenright}{\kern0pt}}%
}%
\SNIP{Hybrids-Paper-Statements:context:gzw-found-decA+1-0}{%
\isakeywordONE{context}\isamarkupfalse%
\ gzw{\isacharunderscore}{\kern0pt}found{\isacharunderscore}{\kern0pt}decA%
}%
\SNIP{Hybrids-Paper-Statements:thm:gtg-dind+1-0}{%
\isakeywordONE{thm}\isamarkupfalse%
\ gtg{\isacharunderscore}{\kern0pt}dind%
\isanewline%
}%
\SNIP{Hybrids-Paper-Statements:thm:gtg-dind+1-1}{%
\isa{{\isasymlbrakk}\isaconst{gzw{\isacharunderscore}{\kern0pt}found{\isacharunderscore}{\kern0pt}decA}\ \isavar{mem}\ \isavar{memp}\ \isavar{mpair}\ \isavar{muni}\ \isavar{mpow}\ \isavar{mrep}\ \isavar{msep}\ \isavar{momg}\ \isavar{mch}\ \isavar{gzh}\ \isavar{gzv}{\isacharsemicolon}{\kern0pt}\ \isaconst{gtg{\isacharunderscore}{\kern0pt}dfn}\ \isavar{mem}\ \isavar{Q}{\isacharsemicolon}{\kern0pt}\ {\isasymAnd}\isabound{x}{\isachardot}{\kern0pt}\ {\isacharparenleft}{\kern0pt}{\isasymAnd}\isabound{y}{\isachardot}{\kern0pt}\ \isavar{mem}\ \isabound{y}\ \isabound{x}\ {\isasymLongrightarrow}\ \isavar{Q}\ {\isacharparenleft}{\kern0pt}\isaconst{case{\isacharunderscore}{\kern0pt}nat}\ \isabound{y}\ \isavar{{\isasymeta}}{\isacharparenright}{\kern0pt}{\isacharparenright}{\kern0pt}\ {\isasymLongrightarrow}\ \isavar{Q}\ {\isacharparenleft}{\kern0pt}\isaconst{case{\isacharunderscore}{\kern0pt}nat}\ \isabound{x}\ \isavar{{\isasymeta}}{\isacharparenright}{\kern0pt}{\isasymrbrakk}\ {\isasymLongrightarrow}\ \isavar{Q}\ {\isacharparenleft}{\kern0pt}\isaconst{case{\isacharunderscore}{\kern0pt}nat}\ \isavar{x}\ \isavar{{\isasymeta}}{\isacharparenright}{\kern0pt}}%
}%
\SNIP{Hybrids-Paper-Statements:thm:gtg-found-hol+1-0}{%
\isakeywordONE{thm}\isamarkupfalse%
\ gtg{\isacharunderscore}{\kern0pt}found{\isacharunderscore}{\kern0pt}hol%
\isanewline%
}%
\SNIP{Hybrids-Paper-Statements:thm:gtg-found-hol+1-1}{%
\isa{{\isasymlbrakk}\isaconst{gzw{\isacharunderscore}{\kern0pt}found{\isacharunderscore}{\kern0pt}decA}\ \isavar{mem}\ \isavar{memp}\ \isavar{mpair}\ \isavar{muni}\ \isavar{mpow}\ \isavar{mrep}\ \isavar{msep}\ \isavar{momg}\ \isavar{mch}\ \isavar{gzh}\ \isavar{gzv}{\isacharsemicolon}{\kern0pt}\ \isavar{mem}\ \isavar{y{\isadigit{0}}{\isachardot}{\kern0pt}{\isadigit{0}}}\ \isavar{x}{\isasymrbrakk}\ {\isasymLongrightarrow}\ {\isasymexists}\isabound{y}{\isachardot}{\kern0pt}\ \isavar{mem}\ \isabound{y}\ \isavar{x}\ {\isasymand}\ {\isacharparenleft}{\kern0pt}{\isasymforall}\isabound{z}{\isachardot}{\kern0pt}\ \isavar{mem}\ \isabound{z}\ \isabound{y}\ {\isasymlongrightarrow}\ {\isasymnot}\ \isavar{mem}\ \isabound{z}\ \isavar{x}{\isacharparenright}{\kern0pt}}%
}%
\SNIP{Hybrids-Paper-Statements:context:gzw-sepA+1-0}{%
\isakeywordONE{context}\isamarkupfalse%
\ gzw{\isacharunderscore}{\kern0pt}sepA%
}%
\SNIP{Hybrids-Paper-Statements:thm:gtg-dsep+1-0}{%
\isakeywordONE{thm}\isamarkupfalse%
\ gtg{\isacharunderscore}{\kern0pt}dsep%
\isanewline%
}%
\SNIP{Hybrids-Paper-Statements:thm:gtg-dsep+1-1}{%
\isa{{\isasymlbrakk}\isaconst{gzw{\isacharunderscore}{\kern0pt}sepA}\ \isavar{mem}\ \isavar{memp}\ \isavar{mpair}\ \isavar{muni}\ \isavar{mpow}\ \isavar{mrep}\ \isavar{msep}\ \isavar{momg}\ \isavar{mch}\ \isavar{gzh}\ \isavar{gzv}{\isacharsemicolon}{\kern0pt}\ \isaconst{gtg{\isacharunderscore}{\kern0pt}dfn}\ \isavar{mem}\ \isavar{Q}{\isasymrbrakk}\ {\isasymLongrightarrow}\ {\isasymexists}\isabound{S}{\isachardot}{\kern0pt}\ {\isasymforall}\isabound{z}{\isachardot}{\kern0pt}\ \isavar{mem}\ \isabound{z}\ \isabound{S}\ {\isacharequal}{\kern0pt}\ {\isacharparenleft}{\kern0pt}\isavar{mem}\ \isabound{z}\ \isavar{A}\ {\isasymand}\ \isavar{Q}\ {\isacharparenleft}{\kern0pt}\isaconst{case{\isacharunderscore}{\kern0pt}nat}\ \isabound{z}\ \isavar{{\isasymrho}}{\isacharparenright}{\kern0pt}{\isacharparenright}{\kern0pt}}%
}%
\SNIP{Hybrids-Paper-Statements:thm:gtg-psep+1-0}{%
\isakeywordONE{thm}\isamarkupfalse%
\ gtg{\isacharunderscore}{\kern0pt}psep%
\isanewline%
}%
\SNIP{Hybrids-Paper-Statements:thm:gtg-psep+1-1}{%
\isa{{\isasymlbrakk}\isaconst{gzw{\isacharunderscore}{\kern0pt}sepA}\ \isavar{mem}\ \isavar{memp}\ \isavar{mpair}\ \isavar{muni}\ \isavar{mpow}\ \isavar{mrep}\ \isavar{msep}\ \isavar{momg}\ \isavar{mch}\ \isavar{gzh}\ \isavar{gzv}{\isacharsemicolon}{\kern0pt}\ \isaconst{gset{\isacharunderscore}{\kern0pt}ops{\isachardot}{\kern0pt}pure{\isacharunderscore}{\kern0pt}fm}\ \isaconst{gzEq}\ \isaconst{gzMem}\ \isaconst{gzAll}\ {\isacharparenleft}{\kern0pt}\isaconst{Suc}\ \isavar{m}{\isacharparenright}{\kern0pt}\ \isavar{{\isasympsi}}{\isacharsemicolon}{\kern0pt}\ \isavar{gzv}\ {\isacharparenleft}{\kern0pt}{\isasymlambda}\isabound{i}{\isachardot}{\kern0pt}\ \isaconst{VS}\ {\isacharparenleft}{\kern0pt}\isavar{{\isasymeta}}\ \isabound{i}{\isacharparenright}{\kern0pt}{\isacharparenright}{\kern0pt}\ \isavar{a}\ {\isacharparenleft}{\kern0pt}\isaconst{VS}\ \isavar{A}{\isacharparenright}{\kern0pt}{\isasymrbrakk}\ {\isasymLongrightarrow}\ {\isasymexists}\isabound{S}{\isachardot}{\kern0pt}\ {\isasymforall}\isabound{z}{\isachardot}{\kern0pt}\ \isavar{mem}\ \isabound{z}\ \isabound{S}\ {\isacharequal}{\kern0pt}\ {\isacharparenleft}{\kern0pt}\isavar{mem}\ \isabound{z}\ \isavar{A}\ {\isasymand}\ \isaconst{gzf{\isacharunderscore}{\kern0pt}frm{\isachardot}{\kern0pt}gml{\isacharunderscore}{\kern0pt}psat}\ \isavar{mem}\ {\isacharparenleft}{\kern0pt}\isaconst{case{\isacharunderscore}{\kern0pt}nat}\ \isabound{z}\ \isavar{{\isasymeta}}{\isacharparenright}{\kern0pt}\ \isavar{{\isasympsi}}\ \isaconst{True}{\isacharparenright}{\kern0pt}}%
}%
\SNIP{Hybrids-Paper-Statements:context:gtg-pibF+1-0}{%
\isakeywordONE{context}\isamarkupfalse%
\ gtg{\isacharunderscore}{\kern0pt}pibF%
}%
\SNIP{Hybrids-Paper-Statements:thm:gtg-found-ind+1-0}{%
\isakeywordONE{thm}\isamarkupfalse%
\ gtg{\isacharunderscore}{\kern0pt}found{\isacharunderscore}{\kern0pt}ind%
\isanewline%
}%
\SNIP{Hybrids-Paper-Statements:thm:gtg-found-ind+1-1}{%
\isa{{\isasymlbrakk}\isaconst{gtg{\isacharunderscore}{\kern0pt}pibF}\ \isavar{sS}\ \isavar{sEq}\ \isavar{sMem}\ \isavar{sAll}\ \isavar{W}\ \isavar{HS}\ \isavar{ent}\ \isavar{sEmp}\ \isavar{sPair}\ \isavar{sUni}\ \isavar{sPow}\ \isavar{sSep}\ \isavar{sRep}{\isacharsemicolon}{\kern0pt}\ \isaconst{wfcW}\ \isavar{W}\ \isavar{{\isasymGamma}}{\isacharsemicolon}{\kern0pt}\ \isavar{W}\ \isavar{p}{\isacharsemicolon}{\kern0pt}\ \isavar{ent}\ \isavar{{\isasymGamma}}\ {\isacharparenleft}{\kern0pt}\isavar{sS}\ \isavar{a}{\isacharparenright}{\kern0pt}{\isacharsemicolon}{\kern0pt}\ {\isasymAnd}\isabound{{\isasymDelta}}\ \isabound{y}{\isachardot}{\kern0pt}\ {\isasymlbrakk}\isaconst{wfcW}\ \isavar{W}\ \isabound{{\isasymDelta}}{\isacharsemicolon}{\kern0pt}\ {\isasymAnd}\isabound{{\isasymphi}}{\isachardot}{\kern0pt}\ \isavar{ent}\ \isavar{{\isasymGamma}}\ \isabound{{\isasymphi}}\ {\isasymLongrightarrow}\ \isavar{ent}\ \isabound{{\isasymDelta}}\ \isabound{{\isasymphi}}{\isacharsemicolon}{\kern0pt}\ \isavar{ent}\ \isabound{{\isasymDelta}}\ {\isacharparenleft}{\kern0pt}\isavar{sS}\ \isabound{y}{\isacharparenright}{\kern0pt}{\isasymrbrakk}\ {\isasymLongrightarrow}\ \isavar{ent}\ \isabound{{\isasymDelta}}\ {\isacharparenleft}{\kern0pt}\isaconst{bsub}\ \isabound{y}\ \isavar{p}\ \isactrlbold B{\isacharparenright}{\kern0pt}{\isacharsemicolon}{\kern0pt}\ {\isasymAnd}\isabound{{\isasymDelta}}\ \isabound{x}{\isachardot}{\kern0pt}\ {\isasymlbrakk}\isaconst{wfcW}\ \isavar{W}\ \isabound{{\isasymDelta}}{\isacharsemicolon}{\kern0pt}\ {\isasymAnd}\isabound{{\isasymphi}}{\isachardot}{\kern0pt}\ \isavar{ent}\ \isavar{{\isasymGamma}}\ \isabound{{\isasymphi}}\ {\isasymLongrightarrow}\ \isavar{ent}\ \isabound{{\isasymDelta}}\ \isabound{{\isasymphi}}{\isacharsemicolon}{\kern0pt}\ \isavar{ent}\ \isabound{{\isasymDelta}}\ {\isacharparenleft}{\kern0pt}\isavar{sS}\ \isabound{x}{\isacharparenright}{\kern0pt}{\isacharsemicolon}{\kern0pt}\ {\isasymAnd}\isabound{{\isasymDelta}{\isacharprime}{\kern0pt}}\ \isabound{y}{\isachardot}{\kern0pt}\ {\isasymlbrakk}\isaconst{wfcW}\ \isavar{W}\ \isabound{{\isasymDelta}{\isacharprime}{\kern0pt}}{\isacharsemicolon}{\kern0pt}\ {\isasymAnd}\isabound{{\isasymphi}}{\isachardot}{\kern0pt}\ \isavar{ent}\ \isabound{{\isasymDelta}}\ \isabound{{\isasymphi}}\ {\isasymLongrightarrow}\ \isavar{ent}\ \isabound{{\isasymDelta}{\isacharprime}{\kern0pt}}\ \isabound{{\isasymphi}}{\isacharsemicolon}{\kern0pt}\ \isavar{ent}\ \isabound{{\isasymDelta}{\isacharprime}{\kern0pt}}\ {\isacharparenleft}{\kern0pt}\isavar{sS}\ \isabound{y}{\isacharparenright}{\kern0pt}{\isacharsemicolon}{\kern0pt}\ \isavar{ent}\ \isabound{{\isasymDelta}{\isacharprime}{\kern0pt}}\ {\isacharparenleft}{\kern0pt}\isavar{sMem}\ \isabound{y}\ \isabound{x}{\isacharparenright}{\kern0pt}{\isasymrbrakk}\ {\isasymLongrightarrow}\ \isavar{ent}\ \isabound{{\isasymDelta}{\isacharprime}{\kern0pt}}\ {\isacharparenleft}{\kern0pt}\isaconst{bsub}\ \isabound{y}\ \isavar{p}{\isacharparenright}{\kern0pt}{\isasymrbrakk}\ {\isasymLongrightarrow}\ \isavar{ent}\ \isabound{{\isasymDelta}}\ {\isacharparenleft}{\kern0pt}\isaconst{bsub}\ \isabound{x}\ \isavar{p}{\isacharparenright}{\kern0pt}{\isasymrbrakk}\ {\isasymLongrightarrow}\ \isavar{ent}\ \isavar{{\isasymGamma}}\ {\isacharparenleft}{\kern0pt}\isaconst{bsub}\ \isavar{a}\ \isavar{p}{\isacharparenright}{\kern0pt}}%
}%
\SNIP{Hybrids-Paper-Statements:thm:gtg-univ-zf+1-0}{%
\isakeywordONE{thm}\isamarkupfalse%
\ gtg{\isacharunderscore}{\kern0pt}univ{\isacharunderscore}{\kern0pt}zf%
\isanewline%
}%
\SNIP{Hybrids-Paper-Statements:thm:gtg-univ-zf+1-1}{%
\isa{{\isasymlbrakk}\isaconst{gtg{\isacharunderscore}{\kern0pt}pibF}\ \isavar{sS}\ \isavar{sEq}\ \isavar{sMem}\ \isavar{sAll}\ \isavar{W}\ \isavar{HS}\ \isavar{ent}\ \isavar{sEmp}\ \isavar{sPair}\ \isavar{sUni}\ \isavar{sPow}\ \isavar{sSep}\ \isavar{sRep}{\isacharsemicolon}{\kern0pt}\ \isaconst{wfcW}\ \isavar{W}\ \isavar{{\isasymDelta}}{\isacharsemicolon}{\kern0pt}\ \isavar{ent}\ \isavar{{\isasymDelta}}\ {\isacharparenleft}{\kern0pt}\isavar{sS}\ \isavar{U}{\isacharparenright}{\kern0pt}{\isacharsemicolon}{\kern0pt}\ \isavar{ent}\ \isavar{{\isasymDelta}}\ {\isacharparenleft}{\kern0pt}\isaconst{gset{\isacharunderscore}{\kern0pt}ops{\isachardot}{\kern0pt}gml{\isacharunderscore}{\kern0pt}Univ{\isadigit{0}}}\ \isavar{sEq}\ \isavar{sMem}\ \isavar{sAll}\ \isavar{U}{\isacharparenright}{\kern0pt}{\isacharsemicolon}{\kern0pt}\ \isaconst{gtg{\isacharunderscore}{\kern0pt}zfax}\ \isavar{ax}{\isasymrbrakk}\ {\isasymLongrightarrow}\ \isavar{ent}\ \isavar{{\isasymDelta}}\ {\isacharparenleft}{\kern0pt}\isaconst{gzms}\ {\isacharbrackleft}{\kern0pt}\isavar{U}{\isacharbrackright}{\kern0pt}\ {\isasymdownharpoonleft}\ \isaconst{gset{\isacharunderscore}{\kern0pt}ops{\isachardot}{\kern0pt}gz{\isacharunderscore}{\kern0pt}tr}\ \isavar{sEq}\ \isavar{sMem}\ \isavar{sAll}\ {\isacharparenleft}{\kern0pt}\isaconst{gtg{\isacharunderscore}{\kern0pt}rz}\ {\isadigit{0}}\ \isavar{ax}{\isacharparenright}{\kern0pt}{\isacharparenright}{\kern0pt}}%
}%
\SNIP{Hybrids-Paper-Statements:thm:gtg-rel-found+1-0}{%
\isakeywordONE{thm}\isamarkupfalse%
\ gtg{\isacharunderscore}{\kern0pt}rel{\isacharunderscore}{\kern0pt}found%
\isanewline%
}%
\SNIP{Hybrids-Paper-Statements:thm:gtg-rel-found+1-1}{%
\isa{{\isasymlbrakk}\isaconst{gtg{\isacharunderscore}{\kern0pt}pibF}\ \isavar{sS}\ \isavar{sEq}\ \isavar{sMem}\ \isavar{sAll}\ \isavar{W}\ \isavar{HS}\ \isavar{ent}\ \isavar{sEmp}\ \isavar{sPair}\ \isavar{sUni}\ \isavar{sPow}\ \isavar{sSep}\ \isavar{sRep}{\isacharsemicolon}{\kern0pt}\ \isaconst{wfcW}\ \isavar{W}\ \isavar{{\isasymDelta}}{\isacharsemicolon}{\kern0pt}\ {\isasymAnd}\isabound{i}{\isachardot}{\kern0pt}\ \isavar{ent}\ \isavar{{\isasymDelta}}\ {\isacharparenleft}{\kern0pt}\isavar{sS}\ {\isacharparenleft}{\kern0pt}\isavar{{\isasymsigma}}\ \isabound{i}{\isacharparenright}{\kern0pt}{\isacharparenright}{\kern0pt}{\isacharsemicolon}{\kern0pt}\ \isavar{{\isasymsigma}}\ \isavar{K}\ {\isacharequal}{\kern0pt}\ \isavar{U}{\isacharsemicolon}{\kern0pt}\ \isavar{ent}\ \isavar{{\isasymDelta}}\ {\isacharparenleft}{\kern0pt}\isaconst{gset{\isacharunderscore}{\kern0pt}ops{\isachardot}{\kern0pt}gml{\isacharunderscore}{\kern0pt}Univ{\isadigit{0}}}\ \isavar{sEq}\ \isavar{sMem}\ \isavar{sAll}\ \isavar{U}{\isacharparenright}{\kern0pt}{\isasymrbrakk}\ {\isasymLongrightarrow}\ \isavar{ent}\ \isavar{{\isasymDelta}}\ {\isacharparenleft}{\kern0pt}\isaconst{gset{\isacharunderscore}{\kern0pt}ops{\isachardot}{\kern0pt}gtg{\isacharunderscore}{\kern0pt}R}\ \isavar{sEq}\ \isavar{sMem}\ \isavar{sAll}\ \isavar{K}\ \isavar{{\isasymsigma}}\ {\isacharparenleft}{\kern0pt}\isaconst{zf{\isacharunderscore}{\kern0pt}syntax{\isachardot}{\kern0pt}zf{\isacharunderscore}{\kern0pt}found}\ {\isasymlbrace}\isaconst{roNot}{\isasymrbrace}\ {\isasymlbrace}\isaconst{roOr}{\isasymrbrace}\ {\isadigit{1}}{\isadigit{0}}\ {\isadigit{1}}{\isadigit{1}}{\isacharparenright}{\kern0pt}{\isacharparenright}{\kern0pt}}%
}%
\SNIP{Hybrids-Paper-Statements:thm:gtg-rel-zfax+1-0}{%
\isakeywordONE{thm}\isamarkupfalse%
\ gtg{\isacharunderscore}{\kern0pt}rel{\isacharunderscore}{\kern0pt}zfax%
\isanewline%
}%
\SNIP{Hybrids-Paper-Statements:thm:gtg-rel-zfax+1-1}{%
\isa{{\isasymlbrakk}\isaconst{gtg{\isacharunderscore}{\kern0pt}pibF}\ \isavar{sS}\ \isavar{sEq}\ \isavar{sMem}\ \isavar{sAll}\ \isavar{W}\ \isavar{HS}\ \isavar{ent}\ \isavar{sEmp}\ \isavar{sPair}\ \isavar{sUni}\ \isavar{sPow}\ \isavar{sSep}\ \isavar{sRep}{\isacharsemicolon}{\kern0pt}\ \isaconst{gtg{\isacharunderscore}{\kern0pt}zfax}\ \isavar{ax}{\isacharsemicolon}{\kern0pt}\ \isaconst{wfcW}\ \isavar{W}\ \isavar{{\isasymDelta}}{\isacharsemicolon}{\kern0pt}\ {\isasymAnd}\isabound{i}{\isachardot}{\kern0pt}\ \isavar{ent}\ \isavar{{\isasymDelta}}\ {\isacharparenleft}{\kern0pt}\isavar{sS}\ {\isacharparenleft}{\kern0pt}\isavar{{\isasymsigma}}\ \isabound{i}{\isacharparenright}{\kern0pt}{\isacharparenright}{\kern0pt}{\isacharsemicolon}{\kern0pt}\ \isavar{{\isasymsigma}}\ \isavar{K}\ {\isacharequal}{\kern0pt}\ \isavar{U}{\isacharsemicolon}{\kern0pt}\ \isavar{ent}\ \isavar{{\isasymDelta}}\ {\isacharparenleft}{\kern0pt}\isaconst{gset{\isacharunderscore}{\kern0pt}ops{\isachardot}{\kern0pt}gml{\isacharunderscore}{\kern0pt}Univ{\isadigit{0}}}\ \isavar{sEq}\ \isavar{sMem}\ \isavar{sAll}\ \isavar{U}{\isacharparenright}{\kern0pt}{\isasymrbrakk}\ {\isasymLongrightarrow}\ \isavar{ent}\ \isavar{{\isasymDelta}}\ {\isacharparenleft}{\kern0pt}\isaconst{gset{\isacharunderscore}{\kern0pt}ops{\isachardot}{\kern0pt}gtg{\isacharunderscore}{\kern0pt}R}\ \isavar{sEq}\ \isavar{sMem}\ \isavar{sAll}\ \isavar{K}\ \isavar{{\isasymsigma}}\ \isavar{ax}{\isacharparenright}{\kern0pt}}%
}%
\SNIP{Hybrids-Paper-Statements:context:gset-ops+1-0}{%
\isakeywordONE{context}\isamarkupfalse%
\ gset{\isacharunderscore}{\kern0pt}ops%
}%
\SNIP{Hybrids-Paper-Statements:thm:gtg-tr-ball+1-0}{%
\isakeywordONE{thm}\isamarkupfalse%
\ gtg{\isacharunderscore}{\kern0pt}tr{\isacharunderscore}{\kern0pt}ball%
\isanewline%
}%
\SNIP{Hybrids-Paper-Statements:thm:gtg-tr-ball+1-1}{%
\isa{\isaconst{gset{\isacharunderscore}{\kern0pt}ops{\isachardot}{\kern0pt}gz{\isacharunderscore}{\kern0pt}tr}\ \isavar{sEq}\ \isavar{sMem}\ \isavar{sAll}\ {\isacharparenleft}{\kern0pt}\isaconst{trm{\isacharunderscore}{\kern0pt}all{\isacharunderscore}{\kern0pt}prim{\isachardot}{\kern0pt}trmAll}\ {\isadigit{1}}{\isadigit{1}}\ {\isacharparenleft}{\kern0pt}\isactrlbold {\isasymnot}\isaconst{trm{\isacharunderscore}{\kern0pt}rel{\isadigit{2}}{\isacharunderscore}{\kern0pt}prim{\isachardot}{\kern0pt}trmRel}\ {\isadigit{1}}{\isadigit{0}}\ \isactrlbold v\isactrlsub {\isadigit{0}}\ {\isacharparenleft}{\kern0pt}\isaconst{trmVar}\ {\isacharparenleft}{\kern0pt}\isaconst{Suc}\ \isavar{j}{\isacharparenright}{\kern0pt}{\isacharparenright}{\kern0pt}\ \isactrlbold {\isasymor}\ \isavar{c}{\isacharparenright}{\kern0pt}{\isacharparenright}{\kern0pt}\ {\isacharequal}{\kern0pt}\ \isaconst{gset{\isacharunderscore}{\kern0pt}ops{\isachardot}{\kern0pt}gml{\isacharunderscore}{\kern0pt}pB}\ \isavar{sMem}\ \isavar{sAll}\ {\isacharparenleft}{\kern0pt}\isaconst{trmVar}\ \isavar{j}{\isacharparenright}{\kern0pt}\ {\isacharparenleft}{\kern0pt}\isaconst{gset{\isacharunderscore}{\kern0pt}ops{\isachardot}{\kern0pt}gz{\isacharunderscore}{\kern0pt}tr}\ \isavar{sEq}\ \isavar{sMem}\ \isavar{sAll}\ \isavar{c}{\isacharparenright}{\kern0pt}}%
}%
\SNIP{Hybrids-Paper-Statements:thm:gx-tr-empty+1-0}{%
\isakeywordONE{thm}\isamarkupfalse%
\ gx{\isacharunderscore}{\kern0pt}tr{\isacharunderscore}{\kern0pt}empty%
\isanewline%
}%
\SNIP{Hybrids-Paper-Statements:thm:gx-tr-empty+1-1}{%
\isa{\isaconst{gset{\isacharunderscore}{\kern0pt}ops{\isachardot}{\kern0pt}gx{\isacharunderscore}{\kern0pt}tr}\ \isavar{sEq}\ \isavar{sMem}\ \isavar{sAll}\ {\isacharbraceleft}{\kern0pt}{\isacharbraceright}{\kern0pt}\ \isavar{ar}\ \isavar{A}\ \isavar{t}\ {\isacharequal}{\kern0pt}\ \isaconst{gset{\isacharunderscore}{\kern0pt}ops{\isachardot}{\kern0pt}gz{\isacharunderscore}{\kern0pt}tr}\ \isavar{sEq}\ \isavar{sMem}\ \isavar{sAll}\ \isavar{t}}%
}%
\SNIP{Hybrids-Paper-Statements:thm:gx-tr-pure+1-0}{%
\isakeywordONE{thm}\isamarkupfalse%
\ gx{\isacharunderscore}{\kern0pt}tr{\isacharunderscore}{\kern0pt}pure%
\isanewline%
}%
\SNIP{Hybrids-Paper-Statements:thm:gx-tr-pure+1-1}{%
\isa{{\isasymlbrakk}\isaconst{zf{\isacharunderscore}{\kern0pt}syntax{\isachardot}{\kern0pt}zz{\isacharunderscore}{\kern0pt}xwf}\ {\isasymlbrace}\isaconst{roNot}{\isasymrbrace}\ {\isasymlbrace}\isaconst{roOr}{\isasymrbrace}\ {\isasymlbrace}\isaconst{roEq}{\isasymrbrace}\ {\isadigit{1}}{\isadigit{0}}\ {\isadigit{1}}{\isadigit{1}}\ \isavar{X}\ \isavar{ar}\ \isavar{{\isasymphi}}{\isacharsemicolon}{\kern0pt}\ \isaconst{fresh}\ \isavar{k}\ \isavar{{\isasymphi}}{\isasymrbrakk}\ {\isasymLongrightarrow}\ \isaconst{gset{\isacharunderscore}{\kern0pt}ops{\isachardot}{\kern0pt}pure{\isacharunderscore}{\kern0pt}fmX}\ \isavar{sEq}\ \isavar{sMem}\ \isavar{sAll}\ \isavar{X}\ \isavar{ar}\ \isavar{A}\ \isavar{k}\ {\isacharparenleft}{\kern0pt}\isaconst{gset{\isacharunderscore}{\kern0pt}ops{\isachardot}{\kern0pt}gx{\isacharunderscore}{\kern0pt}tr}\ \isavar{sEq}\ \isavar{sMem}\ \isavar{sAll}\ \isavar{X}\ \isavar{ar}\ \isavar{A}\ \isavar{{\isasymphi}}{\isacharparenright}{\kern0pt}}%
}%
\SNIP{Hybrids-Paper-Statements:thm:gz-tr-pure+1-0}{%
\isakeywordONE{thm}\isamarkupfalse%
\ gz{\isacharunderscore}{\kern0pt}tr{\isacharunderscore}{\kern0pt}pure%
\isanewline%
}%
\SNIP{Hybrids-Paper-Statements:thm:gz-tr-pure+1-1}{%
\isa{{\isasymlbrakk}\isaconst{zf{\isacharunderscore}{\kern0pt}syntax{\isachardot}{\kern0pt}zz{\isacharunderscore}{\kern0pt}zwf}\ {\isasymlbrace}\isaconst{roNot}{\isasymrbrace}\ {\isasymlbrace}\isaconst{roOr}{\isasymrbrace}\ {\isasymlbrace}\isaconst{roEq}{\isasymrbrace}\ {\isadigit{1}}{\isadigit{0}}\ {\isadigit{1}}{\isadigit{1}}\ \isavar{{\isasymphi}}{\isacharsemicolon}{\kern0pt}\ \isaconst{fresh}\ \isavar{k}\ \isavar{{\isasymphi}}{\isasymrbrakk}\ {\isasymLongrightarrow}\ \isaconst{gset{\isacharunderscore}{\kern0pt}ops{\isachardot}{\kern0pt}pure{\isacharunderscore}{\kern0pt}fm}\ \isavar{sEq}\ \isavar{sMem}\ \isavar{sAll}\ \isavar{k}\ {\isacharparenleft}{\kern0pt}\isaconst{gset{\isacharunderscore}{\kern0pt}ops{\isachardot}{\kern0pt}gz{\isacharunderscore}{\kern0pt}tr}\ \isavar{sEq}\ \isavar{sMem}\ \isavar{sAll}\ \isavar{{\isasymphi}}{\isacharparenright}{\kern0pt}}%
}%
\SNIP{Hybrids-Paper-Statements:thm:pure-fmX-ex+1-0}{%
\isakeywordONE{thm}\isamarkupfalse%
\ pure{\isacharunderscore}{\kern0pt}fmX{\isacharunderscore}{\kern0pt}ex%
\isanewline%
}%
\SNIP{Hybrids-Paper-Statements:thm:pure-fmX-ex+1-1}{%
\isa{\isaconst{gset{\isacharunderscore}{\kern0pt}ops{\isachardot}{\kern0pt}pure{\isacharunderscore}{\kern0pt}fmX}\ \isavar{sEq}\ \isavar{sMem}\ \isavar{sAll}\ \isavar{X}\ \isavar{ar}\ \isavar{A}\ {\isacharparenleft}{\kern0pt}\isaconst{Suc}\ \isavar{k}{\isacharparenright}{\kern0pt}\ \isavar{p}\ {\isasymLongrightarrow}\ \isaconst{gset{\isacharunderscore}{\kern0pt}ops{\isachardot}{\kern0pt}pure{\isacharunderscore}{\kern0pt}fmX}\ \isavar{sEq}\ \isavar{sMem}\ \isavar{sAll}\ \isavar{X}\ \isavar{ar}\ \isavar{A}\ \isavar{k}\ {\isacharparenleft}{\kern0pt}\isactrlbold {\isasymnot}\isavar{sAll}\ {\isacharparenleft}{\kern0pt}\isactrlbold {\isasymlambda}{\isacharparenleft}{\kern0pt}\isactrlbold {\isasymnot}\isavar{p}{\isacharparenright}{\kern0pt}{\isacharparenright}{\kern0pt}{\isacharparenright}{\kern0pt}}%
}%
\SNIP{Hybrids-Paper-Statements:thm:pure-fmX+1-0}{%
\isakeywordONE{thm}\isamarkupfalse%
\ pure{\isacharunderscore}{\kern0pt}fmX{\isachardot}{\kern0pt}induct%
\isanewline%
}%
\SNIP{Hybrids-Paper-Statements:thm:pure-fmX+1-1}{%
\isa{{\isasymlbrakk}\isaconst{gset{\isacharunderscore}{\kern0pt}ops{\isachardot}{\kern0pt}pure{\isacharunderscore}{\kern0pt}fmX}\ \isavar{sEq}\ \isavar{sMem}\ \isavar{sAll}\ \isavar{X}\ \isavar{ar}\ \isavar{A}\ \isavar{x{\isadigit{1}}{\isachardot}{\kern0pt}{\isadigit{0}}}\ \isavar{x{\isadigit{2}}{\isachardot}{\kern0pt}{\isadigit{0}}}{\isacharsemicolon}{\kern0pt}\ {\isasymAnd}\isabound{i}\ \isabound{k}\ \isabound{j}{\isachardot}{\kern0pt}\ {\isasymlbrakk}\isabound{i}\ {\isacharless}{\kern0pt}\ \isabound{k}{\isacharsemicolon}{\kern0pt}\ \isabound{j}\ {\isacharless}{\kern0pt}\ \isabound{k}{\isasymrbrakk}\ {\isasymLongrightarrow}\ \isavar{P}\ \isabound{k}\ {\isacharparenleft}{\kern0pt}\isavar{sMem}\ {\isacharparenleft}{\kern0pt}\isaconst{trmVar}\ \isabound{i}{\isacharparenright}{\kern0pt}\ {\isacharparenleft}{\kern0pt}\isaconst{trmVar}\ \isabound{j}{\isacharparenright}{\kern0pt}{\isacharparenright}{\kern0pt}{\isacharsemicolon}{\kern0pt}\ {\isasymAnd}\isabound{i}\ \isabound{k}\ \isabound{j}{\isachardot}{\kern0pt}\ {\isasymlbrakk}\isabound{i}\ {\isacharless}{\kern0pt}\ \isabound{k}{\isacharsemicolon}{\kern0pt}\ \isabound{j}\ {\isacharless}{\kern0pt}\ \isabound{k}{\isasymrbrakk}\ {\isasymLongrightarrow}\ \isavar{P}\ \isabound{k}\ {\isacharparenleft}{\kern0pt}\isavar{sEq}\ {\isacharparenleft}{\kern0pt}\isaconst{trmVar}\ \isabound{i}{\isacharparenright}{\kern0pt}\ {\isacharparenleft}{\kern0pt}\isaconst{trmVar}\ \isabound{j}{\isacharparenright}{\kern0pt}{\isacharparenright}{\kern0pt}{\isacharsemicolon}{\kern0pt}\ {\isasymAnd}\isabound{k}\ \isabound{p}{\isachardot}{\kern0pt}\ {\isasymlbrakk}\isaconst{gset{\isacharunderscore}{\kern0pt}ops{\isachardot}{\kern0pt}pure{\isacharunderscore}{\kern0pt}fmX}\ \isavar{sEq}\ \isavar{sMem}\ \isavar{sAll}\ \isavar{X}\ \isavar{ar}\ \isavar{A}\ \isabound{k}\ \isabound{p}{\isacharsemicolon}{\kern0pt}\ \isavar{P}\ \isabound{k}\ \isabound{p}{\isasymrbrakk}\ {\isasymLongrightarrow}\ \isavar{P}\ \isabound{k}\ {\isacharparenleft}{\kern0pt}\isactrlbold {\isasymnot}\isabound{p}{\isacharparenright}{\kern0pt}{\isacharsemicolon}{\kern0pt}\ {\isasymAnd}\isabound{k}\ \isabound{p}\ \isabound{q}{\isachardot}{\kern0pt}\ {\isasymlbrakk}\isaconst{gset{\isacharunderscore}{\kern0pt}ops{\isachardot}{\kern0pt}pure{\isacharunderscore}{\kern0pt}fmX}\ \isavar{sEq}\ \isavar{sMem}\ \isavar{sAll}\ \isavar{X}\ \isavar{ar}\ \isavar{A}\ \isabound{k}\ \isabound{p}{\isacharsemicolon}{\kern0pt}\ \isavar{P}\ \isabound{k}\ \isabound{p}{\isacharsemicolon}{\kern0pt}\ \isaconst{gset{\isacharunderscore}{\kern0pt}ops{\isachardot}{\kern0pt}pure{\isacharunderscore}{\kern0pt}fmX}\ \isavar{sEq}\ \isavar{sMem}\ \isavar{sAll}\ \isavar{X}\ \isavar{ar}\ \isavar{A}\ \isabound{k}\ \isabound{q}{\isacharsemicolon}{\kern0pt}\ \isavar{P}\ \isabound{k}\ \isabound{q}{\isasymrbrakk}\ {\isasymLongrightarrow}\ \isavar{P}\ \isabound{k}\ {\isacharparenleft}{\kern0pt}\isabound{p}\ \isactrlbold {\isasymor}\ \isabound{q}{\isacharparenright}{\kern0pt}{\isacharsemicolon}{\kern0pt}\ {\isasymAnd}\isabound{k}\ \isabound{p}{\isachardot}{\kern0pt}\ {\isasymlbrakk}\isaconst{gset{\isacharunderscore}{\kern0pt}ops{\isachardot}{\kern0pt}pure{\isacharunderscore}{\kern0pt}fmX}\ \isavar{sEq}\ \isavar{sMem}\ \isavar{sAll}\ \isavar{X}\ \isavar{ar}\ \isavar{A}\ {\isacharparenleft}{\kern0pt}\isaconst{Suc}\ \isabound{k}{\isacharparenright}{\kern0pt}\ \isabound{p}{\isacharsemicolon}{\kern0pt}\ \isavar{P}\ {\isacharparenleft}{\kern0pt}\isaconst{Suc}\ \isabound{k}{\isacharparenright}{\kern0pt}\ \isabound{p}{\isasymrbrakk}\ {\isasymLongrightarrow}\ \isavar{P}\ \isabound{k}\ {\isacharparenleft}{\kern0pt}\isavar{sAll}\ {\isacharparenleft}{\kern0pt}\isactrlbold {\isasymlambda}\isabound{p}{\isacharparenright}{\kern0pt}{\isacharparenright}{\kern0pt}{\isacharsemicolon}{\kern0pt}\ {\isasymAnd}\isabound{c}\ \isabound{ts}\ \isabound{k}{\isachardot}{\kern0pt}\ {\isasymlbrakk}\isabound{c}\ {\isasymin}\ \isavar{X}{\isacharsemicolon}{\kern0pt}\ \isaconst{length}\ \isabound{ts}\ {\isacharequal}{\kern0pt}\ \isavar{ar}\ \isabound{c}{\isacharsemicolon}{\kern0pt}\ {\isasymforall}\isabound{t}{\isasymin}\isaconst{set}\ \isabound{ts}{\isachardot}{\kern0pt}\ {\isasymexists}\isabound{i}{\isachardot}{\kern0pt}\ \isabound{t}\ {\isacharequal}{\kern0pt}\ \isaconst{trmVar}\ \isabound{i}\ {\isasymand}\ \isabound{i}\ {\isacharless}{\kern0pt}\ \isabound{k}{\isasymrbrakk}\ {\isasymLongrightarrow}\ \isavar{P}\ \isabound{k}\ {\isacharparenleft}{\kern0pt}\isavar{A}\ \isabound{c}\ \isabound{ts}{\isacharparenright}{\kern0pt}{\isasymrbrakk}\ {\isasymLongrightarrow}\ \isavar{P}\ \isavar{x{\isadigit{1}}{\isachardot}{\kern0pt}{\isadigit{0}}}\ \isavar{x{\isadigit{2}}{\isachardot}{\kern0pt}{\isadigit{0}}}}%
}%
\SNIP{Hybrids-Paper-Statements:context:gx-empty+1-0}{%
\isakeywordONE{context}\isamarkupfalse%
\ gx{\isacharunderscore}{\kern0pt}empty%
}%
\SNIP{Hybrids-Paper-Statements:thm:gx-J-ax+1-0}{%
\isakeywordONE{thm}\isamarkupfalse%
\ gx{\isacharunderscore}{\kern0pt}J{\isacharunderscore}{\kern0pt}ax%
\isanewline%
}%
\SNIP{Hybrids-Paper-Statements:thm:gx-J-ax+1-1}{%
\isa{{\isasymlbrakk}\isaconst{gx{\isacharunderscore}{\kern0pt}empty}\ \isavar{sS}\ \isavar{sEq}\ \isavar{sMem}\ \isavar{sAll}\ \isavar{W}\ \isavar{HS}\ \isavar{ent}\ \isavar{sEmp}\ \isavar{xops}\ \isavar{xar}\ \isavar{XA}{\isacharsemicolon}{\kern0pt}\ {\isasymAnd}\isabound{{\isasymDelta}}{\isachardot}{\kern0pt}\ {\isasymlbrakk}\isaconst{wfcW}\ \isavar{W}\ \isabound{{\isasymDelta}}{\isacharsemicolon}{\kern0pt}\ {\isasymAnd}\isabound{i}{\isachardot}{\kern0pt}\ \isabound{i}\ {\isacharless}{\kern0pt}\ \isavar{K}\ {\isasymLongrightarrow}\ \isavar{sS}\ {\isacharparenleft}{\kern0pt}\isaconst{trmVar}\ \isabound{i}{\isacharparenright}{\kern0pt}\ {\isacharbar}{\kern0pt}{\isasymin}{\isacharbar}{\kern0pt}\ \isabound{{\isasymDelta}}{\isasymrbrakk}\ {\isasymLongrightarrow}\ \isavar{ent}\ \isabound{{\isasymDelta}}\ {\isacharparenleft}{\kern0pt}\isaconst{gset{\isacharunderscore}{\kern0pt}ops{\isachardot}{\kern0pt}gx{\isacharunderscore}{\kern0pt}tr}\ \isavar{sEq}\ \isavar{sMem}\ \isavar{sAll}\ \isavar{xops}\ \isavar{xar}\ \isavar{XA}\ \isavar{c}{\isacharparenright}{\kern0pt}{\isasymrbrakk}\ {\isasymLongrightarrow}\ \isaconst{gx{\isacharunderscore}{\kern0pt}set{\isachardot}{\kern0pt}gx{\isacharunderscore}{\kern0pt}J}\ \isavar{sS}\ \isavar{sEq}\ \isavar{sMem}\ \isavar{sAll}\ \isavar{ent}\ \isavar{xops}\ \isavar{xar}\ \isavar{XA}\ \isavar{{\isasymGamma}}\ \isavar{c}}%
}%
\SNIP{Hybrids-Paper-Statements:thm:gx-case-allE+1-0}{%
\isakeywordONE{thm}\isamarkupfalse%
\ gx{\isacharunderscore}{\kern0pt}case{\isacharunderscore}{\kern0pt}allE%
\isanewline%
}%
\SNIP{Hybrids-Paper-Statements:thm:gx-case-allE+1-1}{%
\isa{{\isasymlbrakk}\isaconst{gx{\isacharunderscore}{\kern0pt}empty}\ \isavar{sS}\ \isavar{sEq}\ \isavar{sMem}\ \isavar{sAll}\ \isavar{W}\ \isavar{HS}\ \isavar{ent}\ \isavar{sEmp}\ \isavar{xops}\ \isavar{xar}\ \isavar{XA}{\isacharsemicolon}{\kern0pt}\ \isaconst{zf{\isacharunderscore}{\kern0pt}syntax{\isachardot}{\kern0pt}zz{\isacharunderscore}{\kern0pt}xwf}\ {\isasymlbrace}\isaconst{roNot}{\isasymrbrace}\ {\isasymlbrace}\isaconst{roOr}{\isasymrbrace}\ {\isasymlbrace}\isaconst{roEq}{\isasymrbrace}\ {\isadigit{1}}{\isadigit{0}}\ {\isadigit{1}}{\isadigit{1}}\ \isavar{xops}\ \isavar{xar}\ \isavar{b}{\isacharsemicolon}{\kern0pt}\ \isaconst{zf{\isacharunderscore}{\kern0pt}syntax{\isachardot}{\kern0pt}zz{\isacharunderscore}{\kern0pt}xwf}\ {\isasymlbrace}\isaconst{roNot}{\isasymrbrace}\ {\isasymlbrace}\isaconst{roOr}{\isasymrbrace}\ {\isasymlbrace}\isaconst{roEq}{\isasymrbrace}\ {\isadigit{1}}{\isadigit{0}}\ {\isadigit{1}}{\isadigit{1}}\ \isavar{xops}\ \isavar{xar}\ {\isacharparenleft}{\kern0pt}\isaconst{binst}\ \isavar{a}\ \isavar{b}{\isacharparenright}{\kern0pt}{\isacharsemicolon}{\kern0pt}\ \isaconst{gx{\isacharunderscore}{\kern0pt}set{\isachardot}{\kern0pt}gx{\isacharunderscore}{\kern0pt}J}\ \isavar{sS}\ \isavar{sEq}\ \isavar{sMem}\ \isavar{sAll}\ \isavar{ent}\ \isavar{xops}\ \isavar{xar}\ \isavar{XA}\ \isavar{{\isasymGamma}}\ {\isacharparenleft}{\kern0pt}\isaconst{trm{\isacharunderscore}{\kern0pt}all{\isacharunderscore}{\kern0pt}prim{\isachardot}{\kern0pt}trmAll}\ {\isadigit{1}}{\isadigit{1}}\ \isavar{b}{\isacharparenright}{\kern0pt}{\isasymrbrakk}\ {\isasymLongrightarrow}\ \isaconst{gx{\isacharunderscore}{\kern0pt}set{\isachardot}{\kern0pt}gx{\isacharunderscore}{\kern0pt}J}\ \isavar{sS}\ \isavar{sEq}\ \isavar{sMem}\ \isavar{sAll}\ \isavar{ent}\ \isavar{xops}\ \isavar{xar}\ \isavar{XA}\ \isavar{{\isasymGamma}}\ {\isacharparenleft}{\kern0pt}\isaconst{binst}\ \isavar{a}\ \isavar{b}{\isacharparenright}{\kern0pt}}%
}%
\SNIP{Hybrids-Paper-Statements:thm:gx-case-allI+1-0}{%
\isakeywordONE{thm}\isamarkupfalse%
\ gx{\isacharunderscore}{\kern0pt}case{\isacharunderscore}{\kern0pt}allI%
\isanewline%
}%
\SNIP{Hybrids-Paper-Statements:thm:gx-case-allI+1-1}{%
\isa{{\isasymlbrakk}\isaconst{gx{\isacharunderscore}{\kern0pt}empty}\ \isavar{sS}\ \isavar{sEq}\ \isavar{sMem}\ \isavar{sAll}\ \isavar{W}\ \isavar{HS}\ \isavar{ent}\ \isavar{sEmp}\ \isavar{xops}\ \isavar{xar}\ \isavar{XA}{\isacharsemicolon}{\kern0pt}\ {\isasymAnd}\isabound{{\isasympsi}}{\isachardot}{\kern0pt}\ \isabound{{\isasympsi}}\ {\isacharbar}{\kern0pt}{\isasymin}{\isacharbar}{\kern0pt}\ \isavar{{\isasymGamma}}\ {\isasymLongrightarrow}\ \isaconst{zf{\isacharunderscore}{\kern0pt}syntax{\isachardot}{\kern0pt}zz{\isacharunderscore}{\kern0pt}xwf}\ {\isasymlbrace}\isaconst{roNot}{\isasymrbrace}\ {\isasymlbrace}\isaconst{roOr}{\isasymrbrace}\ {\isasymlbrace}\isaconst{roEq}{\isasymrbrace}\ {\isadigit{1}}{\isadigit{0}}\ {\isadigit{1}}{\isadigit{1}}\ \isavar{xops}\ \isavar{xar}\ \isabound{{\isasympsi}}{\isacharsemicolon}{\kern0pt}\ \isaconst{gx{\isacharunderscore}{\kern0pt}set{\isachardot}{\kern0pt}gx{\isacharunderscore}{\kern0pt}J}\ \isavar{sS}\ \isavar{sEq}\ \isavar{sMem}\ \isavar{sAll}\ \isavar{ent}\ \isavar{xops}\ \isavar{xar}\ \isavar{XA}\ {\isacharparenleft}{\kern0pt}{\isasymupharpoonleft}\isavar{{\isasymGamma}}{\isacharparenright}{\kern0pt}\ \isavar{b}{\isasymrbrakk}\ {\isasymLongrightarrow}\ \isaconst{gx{\isacharunderscore}{\kern0pt}set{\isachardot}{\kern0pt}gx{\isacharunderscore}{\kern0pt}J}\ \isavar{sS}\ \isavar{sEq}\ \isavar{sMem}\ \isavar{sAll}\ \isavar{ent}\ \isavar{xops}\ \isavar{xar}\ \isavar{XA}\ \isavar{{\isasymGamma}}\ {\isacharparenleft}{\kern0pt}\isaconst{trm{\isacharunderscore}{\kern0pt}all{\isacharunderscore}{\kern0pt}prim{\isachardot}{\kern0pt}trmAll}\ {\isadigit{1}}{\isadigit{1}}\ \isavar{b}{\isacharparenright}{\kern0pt}}%
}%
\SNIP{Hybrids-Paper-Statements:thm:gx-case-disjE+1-0}{%
\isakeywordONE{thm}\isamarkupfalse%
\ gx{\isacharunderscore}{\kern0pt}case{\isacharunderscore}{\kern0pt}disjE%
\isanewline%
}%
\SNIP{Hybrids-Paper-Statements:thm:gx-case-disjE+1-1}{%
\isa{{\isasymlbrakk}\isaconst{gx{\isacharunderscore}{\kern0pt}empty}\ \isavar{sS}\ \isavar{sEq}\ \isavar{sMem}\ \isavar{sAll}\ \isavar{W}\ \isavar{HS}\ \isavar{ent}\ \isavar{sEmp}\ \isavar{xops}\ \isavar{xar}\ \isavar{XA}{\isacharsemicolon}{\kern0pt}\ \isaconst{gx{\isacharunderscore}{\kern0pt}set{\isachardot}{\kern0pt}gx{\isacharunderscore}{\kern0pt}J}\ \isavar{sS}\ \isavar{sEq}\ \isavar{sMem}\ \isavar{sAll}\ \isavar{ent}\ \isavar{xops}\ \isavar{xar}\ \isavar{XA}\ \isavar{{\isasymGamma}}\ {\isacharparenleft}{\kern0pt}\isavar{a}\ \isactrlbold {\isasymor}\ \isavar{b}{\isacharparenright}{\kern0pt}{\isacharsemicolon}{\kern0pt}\ \isaconst{gx{\isacharunderscore}{\kern0pt}set{\isachardot}{\kern0pt}gx{\isacharunderscore}{\kern0pt}J}\ \isavar{sS}\ \isavar{sEq}\ \isavar{sMem}\ \isavar{sAll}\ \isavar{ent}\ \isavar{xops}\ \isavar{xar}\ \isavar{XA}\ {\isacharparenleft}{\kern0pt}\isavar{a}\ {\isasymtriangleright}\ \isavar{{\isasymGamma}}{\isacharparenright}{\kern0pt}\ \isavar{c}{\isacharsemicolon}{\kern0pt}\ \isaconst{gx{\isacharunderscore}{\kern0pt}set{\isachardot}{\kern0pt}gx{\isacharunderscore}{\kern0pt}J}\ \isavar{sS}\ \isavar{sEq}\ \isavar{sMem}\ \isavar{sAll}\ \isavar{ent}\ \isavar{xops}\ \isavar{xar}\ \isavar{XA}\ {\isacharparenleft}{\kern0pt}\isavar{b}\ {\isasymtriangleright}\ \isavar{{\isasymGamma}}{\isacharparenright}{\kern0pt}\ \isavar{c}{\isasymrbrakk}\ {\isasymLongrightarrow}\ \isaconst{gx{\isacharunderscore}{\kern0pt}set{\isachardot}{\kern0pt}gx{\isacharunderscore}{\kern0pt}J}\ \isavar{sS}\ \isavar{sEq}\ \isavar{sMem}\ \isavar{sAll}\ \isavar{ent}\ \isavar{xops}\ \isavar{xar}\ \isavar{XA}\ \isavar{{\isasymGamma}}\ \isavar{c}}%
}%
\SNIP{Hybrids-Paper-Statements:thm:gx-case-disjI1+1-0}{%
\isakeywordONE{thm}\isamarkupfalse%
\ gx{\isacharunderscore}{\kern0pt}case{\isacharunderscore}{\kern0pt}disjI{\isadigit{1}}%
\isanewline%
}%
\SNIP{Hybrids-Paper-Statements:thm:gx-case-disjI1+1-1}{%
\isa{{\isasymlbrakk}\isaconst{gx{\isacharunderscore}{\kern0pt}empty}\ \isavar{sS}\ \isavar{sEq}\ \isavar{sMem}\ \isavar{sAll}\ \isavar{W}\ \isavar{HS}\ \isavar{ent}\ \isavar{sEmp}\ \isavar{xops}\ \isavar{xar}\ \isavar{XA}{\isacharsemicolon}{\kern0pt}\ \isaconst{gx{\isacharunderscore}{\kern0pt}set{\isachardot}{\kern0pt}gx{\isacharunderscore}{\kern0pt}J}\ \isavar{sS}\ \isavar{sEq}\ \isavar{sMem}\ \isavar{sAll}\ \isavar{ent}\ \isavar{xops}\ \isavar{xar}\ \isavar{XA}\ \isavar{{\isasymGamma}}\ \isavar{a}{\isasymrbrakk}\ {\isasymLongrightarrow}\ \isaconst{gx{\isacharunderscore}{\kern0pt}set{\isachardot}{\kern0pt}gx{\isacharunderscore}{\kern0pt}J}\ \isavar{sS}\ \isavar{sEq}\ \isavar{sMem}\ \isavar{sAll}\ \isavar{ent}\ \isavar{xops}\ \isavar{xar}\ \isavar{XA}\ \isavar{{\isasymGamma}}\ {\isacharparenleft}{\kern0pt}\isavar{a}\ \isactrlbold {\isasymor}\ \isavar{b}{\isacharparenright}{\kern0pt}}%
}%
\SNIP{Hybrids-Paper-Statements:thm:gx-case-disjI2+1-0}{%
\isakeywordONE{thm}\isamarkupfalse%
\ gx{\isacharunderscore}{\kern0pt}case{\isacharunderscore}{\kern0pt}disjI{\isadigit{2}}%
\isanewline%
}%
\SNIP{Hybrids-Paper-Statements:thm:gx-case-disjI2+1-1}{%
\isa{{\isasymlbrakk}\isaconst{gx{\isacharunderscore}{\kern0pt}empty}\ \isavar{sS}\ \isavar{sEq}\ \isavar{sMem}\ \isavar{sAll}\ \isavar{W}\ \isavar{HS}\ \isavar{ent}\ \isavar{sEmp}\ \isavar{xops}\ \isavar{xar}\ \isavar{XA}{\isacharsemicolon}{\kern0pt}\ \isaconst{gx{\isacharunderscore}{\kern0pt}set{\isachardot}{\kern0pt}gx{\isacharunderscore}{\kern0pt}J}\ \isavar{sS}\ \isavar{sEq}\ \isavar{sMem}\ \isavar{sAll}\ \isavar{ent}\ \isavar{xops}\ \isavar{xar}\ \isavar{XA}\ \isavar{{\isasymGamma}}\ \isavar{b}{\isasymrbrakk}\ {\isasymLongrightarrow}\ \isaconst{gx{\isacharunderscore}{\kern0pt}set{\isachardot}{\kern0pt}gx{\isacharunderscore}{\kern0pt}J}\ \isavar{sS}\ \isavar{sEq}\ \isavar{sMem}\ \isavar{sAll}\ \isavar{ent}\ \isavar{xops}\ \isavar{xar}\ \isavar{XA}\ \isavar{{\isasymGamma}}\ {\isacharparenleft}{\kern0pt}\isavar{a}\ \isactrlbold {\isasymor}\ \isavar{b}{\isacharparenright}{\kern0pt}}%
}%
\SNIP{Hybrids-Paper-Statements:thm:gx-case-dnegE+1-0}{%
\isakeywordONE{thm}\isamarkupfalse%
\ gx{\isacharunderscore}{\kern0pt}case{\isacharunderscore}{\kern0pt}dnegE%
\isanewline%
}%
\SNIP{Hybrids-Paper-Statements:thm:gx-case-dnegE+1-1}{%
\isa{{\isasymlbrakk}\isaconst{gx{\isacharunderscore}{\kern0pt}empty}\ \isavar{sS}\ \isavar{sEq}\ \isavar{sMem}\ \isavar{sAll}\ \isavar{W}\ \isavar{HS}\ \isavar{ent}\ \isavar{sEmp}\ \isavar{xops}\ \isavar{xar}\ \isavar{XA}{\isacharsemicolon}{\kern0pt}\ \isaconst{gx{\isacharunderscore}{\kern0pt}set{\isachardot}{\kern0pt}gx{\isacharunderscore}{\kern0pt}J}\ \isavar{sS}\ \isavar{sEq}\ \isavar{sMem}\ \isavar{sAll}\ \isavar{ent}\ \isavar{xops}\ \isavar{xar}\ \isavar{XA}\ \isavar{{\isasymGamma}}\ {\isacharparenleft}{\kern0pt}\isactrlbold {\isasymnot}\isactrlbold {\isasymnot}\isavar{a}{\isacharparenright}{\kern0pt}{\isasymrbrakk}\ {\isasymLongrightarrow}\ \isaconst{gx{\isacharunderscore}{\kern0pt}set{\isachardot}{\kern0pt}gx{\isacharunderscore}{\kern0pt}J}\ \isavar{sS}\ \isavar{sEq}\ \isavar{sMem}\ \isavar{sAll}\ \isavar{ent}\ \isavar{xops}\ \isavar{xar}\ \isavar{XA}\ \isavar{{\isasymGamma}}\ \isavar{a}}%
}%
\SNIP{Hybrids-Paper-Statements:thm:gx-case-eq-refl+1-0}{%
\isakeywordONE{thm}\isamarkupfalse%
\ gx{\isacharunderscore}{\kern0pt}case{\isacharunderscore}{\kern0pt}eq{\isacharunderscore}{\kern0pt}refl%
\isanewline%
}%
\SNIP{Hybrids-Paper-Statements:thm:gx-case-eq-refl+1-1}{%
\isa{{\isasymlbrakk}\isaconst{gx{\isacharunderscore}{\kern0pt}empty}\ \isavar{sS}\ \isavar{sEq}\ \isavar{sMem}\ \isavar{sAll}\ \isavar{W}\ \isavar{HS}\ \isavar{ent}\ \isavar{sEmp}\ \isavar{xops}\ \isavar{xar}\ \isavar{XA}{\isacharsemicolon}{\kern0pt}\ \isaconst{zf{\isacharunderscore}{\kern0pt}syntax{\isachardot}{\kern0pt}zz{\isacharunderscore}{\kern0pt}xwf}\ {\isasymlbrace}\isaconst{roNot}{\isasymrbrace}\ {\isasymlbrace}\isaconst{roOr}{\isasymrbrace}\ {\isasymlbrace}\isaconst{roEq}{\isasymrbrace}\ {\isadigit{1}}{\isadigit{0}}\ {\isadigit{1}}{\isadigit{1}}\ \isavar{xops}\ \isavar{xar}\ {\isacharparenleft}{\kern0pt}\isavar{a}\ \isactrlbold {\isacharequal}{\kern0pt}\ \isavar{a}{\isacharparenright}{\kern0pt}{\isasymrbrakk}\ {\isasymLongrightarrow}\ \isaconst{gx{\isacharunderscore}{\kern0pt}set{\isachardot}{\kern0pt}gx{\isacharunderscore}{\kern0pt}J}\ \isavar{sS}\ \isavar{sEq}\ \isavar{sMem}\ \isavar{sAll}\ \isavar{ent}\ \isavar{xops}\ \isavar{xar}\ \isavar{XA}\ \isavar{{\isasymGamma}}\ {\isacharparenleft}{\kern0pt}\isavar{a}\ \isactrlbold {\isacharequal}{\kern0pt}\ \isavar{a}{\isacharparenright}{\kern0pt}}%
}%
\SNIP{Hybrids-Paper-Statements:thm:gx-case-eq-subs+1-0}{%
\isakeywordONE{thm}\isamarkupfalse%
\ gx{\isacharunderscore}{\kern0pt}case{\isacharunderscore}{\kern0pt}eq{\isacharunderscore}{\kern0pt}subs%
\isanewline%
}%
\SNIP{Hybrids-Paper-Statements:thm:gx-case-eq-subs+1-1}{%
\isa{{\isasymlbrakk}\isaconst{gx{\isacharunderscore}{\kern0pt}empty}\ \isavar{sS}\ \isavar{sEq}\ \isavar{sMem}\ \isavar{sAll}\ \isavar{W}\ \isavar{HS}\ \isavar{ent}\ \isavar{sEmp}\ \isavar{xops}\ \isavar{xar}\ \isavar{XA}{\isacharsemicolon}{\kern0pt}\ \isaconst{zf{\isacharunderscore}{\kern0pt}syntax{\isachardot}{\kern0pt}zz{\isacharunderscore}{\kern0pt}xwf}\ {\isasymlbrace}\isaconst{roNot}{\isasymrbrace}\ {\isasymlbrace}\isaconst{roOr}{\isasymrbrace}\ {\isasymlbrace}\isaconst{roEq}{\isasymrbrace}\ {\isadigit{1}}{\isadigit{0}}\ {\isadigit{1}}{\isadigit{1}}\ \isavar{xops}\ \isavar{xar}\ {\isacharparenleft}{\kern0pt}\isavar{a}\ \isactrlbold {\isacharequal}{\kern0pt}\ \isavar{b}{\isacharparenright}{\kern0pt}{\isacharsemicolon}{\kern0pt}\ \isaconst{zf{\isacharunderscore}{\kern0pt}syntax{\isachardot}{\kern0pt}zz{\isacharunderscore}{\kern0pt}xwf}\ {\isasymlbrace}\isaconst{roNot}{\isasymrbrace}\ {\isasymlbrace}\isaconst{roOr}{\isasymrbrace}\ {\isasymlbrace}\isaconst{roEq}{\isasymrbrace}\ {\isadigit{1}}{\isadigit{0}}\ {\isadigit{1}}{\isadigit{1}}\ \isavar{xops}\ \isavar{xar}\ {\isacharparenleft}{\kern0pt}{\isacharbrackleft}{\kern0pt}\isavar{i}{\isasymZpinj}\isavar{a}{\isacharbrackright}{\kern0pt}\isavar{c}{\isacharparenright}{\kern0pt}{\isacharsemicolon}{\kern0pt}\ \isaconst{gx{\isacharunderscore}{\kern0pt}set{\isachardot}{\kern0pt}gx{\isacharunderscore}{\kern0pt}J}\ \isavar{sS}\ \isavar{sEq}\ \isavar{sMem}\ \isavar{sAll}\ \isavar{ent}\ \isavar{xops}\ \isavar{xar}\ \isavar{XA}\ \isavar{{\isasymGamma}}\ {\isacharparenleft}{\kern0pt}\isavar{a}\ \isactrlbold {\isacharequal}{\kern0pt}\ \isavar{b}{\isacharparenright}{\kern0pt}{\isacharsemicolon}{\kern0pt}\ \isaconst{gx{\isacharunderscore}{\kern0pt}set{\isachardot}{\kern0pt}gx{\isacharunderscore}{\kern0pt}J}\ \isavar{sS}\ \isavar{sEq}\ \isavar{sMem}\ \isavar{sAll}\ \isavar{ent}\ \isavar{xops}\ \isavar{xar}\ \isavar{XA}\ \isavar{{\isasymGamma}}\ {\isacharparenleft}{\kern0pt}{\isacharbrackleft}{\kern0pt}\isavar{i}{\isasymZpinj}\isavar{a}{\isacharbrackright}{\kern0pt}\isavar{c}{\isacharparenright}{\kern0pt}{\isasymrbrakk}\ {\isasymLongrightarrow}\ \isaconst{gx{\isacharunderscore}{\kern0pt}set{\isachardot}{\kern0pt}gx{\isacharunderscore}{\kern0pt}J}\ \isavar{sS}\ \isavar{sEq}\ \isavar{sMem}\ \isavar{sAll}\ \isavar{ent}\ \isavar{xops}\ \isavar{xar}\ \isavar{XA}\ \isavar{{\isasymGamma}}\ {\isacharparenleft}{\kern0pt}{\isacharbrackleft}{\kern0pt}\isavar{i}{\isasymZpinj}\isavar{b}{\isacharbrackright}{\kern0pt}\isavar{c}{\isacharparenright}{\kern0pt}}%
}%
\SNIP{Hybrids-Paper-Statements:thm:gx-case-eq-sym+1-0}{%
\isakeywordONE{thm}\isamarkupfalse%
\ gx{\isacharunderscore}{\kern0pt}case{\isacharunderscore}{\kern0pt}eq{\isacharunderscore}{\kern0pt}sym%
\isanewline%
}%
\SNIP{Hybrids-Paper-Statements:thm:gx-case-eq-sym+1-1}{%
\isa{{\isasymlbrakk}\isaconst{gx{\isacharunderscore}{\kern0pt}empty}\ \isavar{sS}\ \isavar{sEq}\ \isavar{sMem}\ \isavar{sAll}\ \isavar{W}\ \isavar{HS}\ \isavar{ent}\ \isavar{sEmp}\ \isavar{xops}\ \isavar{xar}\ \isavar{XA}{\isacharsemicolon}{\kern0pt}\ \isaconst{gx{\isacharunderscore}{\kern0pt}set{\isachardot}{\kern0pt}gx{\isacharunderscore}{\kern0pt}J}\ \isavar{sS}\ \isavar{sEq}\ \isavar{sMem}\ \isavar{sAll}\ \isavar{ent}\ \isavar{xops}\ \isavar{xar}\ \isavar{XA}\ \isavar{{\isasymGamma}}\ {\isacharparenleft}{\kern0pt}\isavar{a}\ \isactrlbold {\isacharequal}{\kern0pt}\ \isavar{b}{\isacharparenright}{\kern0pt}{\isasymrbrakk}\ {\isasymLongrightarrow}\ \isaconst{gx{\isacharunderscore}{\kern0pt}set{\isachardot}{\kern0pt}gx{\isacharunderscore}{\kern0pt}J}\ \isavar{sS}\ \isavar{sEq}\ \isavar{sMem}\ \isavar{sAll}\ \isavar{ent}\ \isavar{xops}\ \isavar{xar}\ \isavar{XA}\ \isavar{{\isasymGamma}}\ {\isacharparenleft}{\kern0pt}\isavar{b}\ \isactrlbold {\isacharequal}{\kern0pt}\ \isavar{a}{\isacharparenright}{\kern0pt}}%
}%
\SNIP{Hybrids-Paper-Statements:thm:gx-case-eq-trans+1-0}{%
\isakeywordONE{thm}\isamarkupfalse%
\ gx{\isacharunderscore}{\kern0pt}case{\isacharunderscore}{\kern0pt}eq{\isacharunderscore}{\kern0pt}trans%
\isanewline%
}%
\SNIP{Hybrids-Paper-Statements:thm:gx-case-eq-trans+1-1}{%
\isa{{\isasymlbrakk}\isaconst{gx{\isacharunderscore}{\kern0pt}empty}\ \isavar{sS}\ \isavar{sEq}\ \isavar{sMem}\ \isavar{sAll}\ \isavar{W}\ \isavar{HS}\ \isavar{ent}\ \isavar{sEmp}\ \isavar{xops}\ \isavar{xar}\ \isavar{XA}{\isacharsemicolon}{\kern0pt}\ \isaconst{gx{\isacharunderscore}{\kern0pt}set{\isachardot}{\kern0pt}gx{\isacharunderscore}{\kern0pt}J}\ \isavar{sS}\ \isavar{sEq}\ \isavar{sMem}\ \isavar{sAll}\ \isavar{ent}\ \isavar{xops}\ \isavar{xar}\ \isavar{XA}\ \isavar{{\isasymGamma}}\ {\isacharparenleft}{\kern0pt}\isavar{a}\ \isactrlbold {\isacharequal}{\kern0pt}\ \isavar{b}{\isacharparenright}{\kern0pt}{\isacharsemicolon}{\kern0pt}\ \isaconst{gx{\isacharunderscore}{\kern0pt}set{\isachardot}{\kern0pt}gx{\isacharunderscore}{\kern0pt}J}\ \isavar{sS}\ \isavar{sEq}\ \isavar{sMem}\ \isavar{sAll}\ \isavar{ent}\ \isavar{xops}\ \isavar{xar}\ \isavar{XA}\ \isavar{{\isasymGamma}}\ {\isacharparenleft}{\kern0pt}\isavar{b}\ \isactrlbold {\isacharequal}{\kern0pt}\ \isavar{c}{\isacharparenright}{\kern0pt}{\isasymrbrakk}\ {\isasymLongrightarrow}\ \isaconst{gx{\isacharunderscore}{\kern0pt}set{\isachardot}{\kern0pt}gx{\isacharunderscore}{\kern0pt}J}\ \isavar{sS}\ \isavar{sEq}\ \isavar{sMem}\ \isavar{sAll}\ \isavar{ent}\ \isavar{xops}\ \isavar{xar}\ \isavar{XA}\ \isavar{{\isasymGamma}}\ {\isacharparenleft}{\kern0pt}\isavar{a}\ \isactrlbold {\isacharequal}{\kern0pt}\ \isavar{c}{\isacharparenright}{\kern0pt}}%
}%
\SNIP{Hybrids-Paper-Statements:thm:gx-case-exE+1-0}{%
\isakeywordONE{thm}\isamarkupfalse%
\ gx{\isacharunderscore}{\kern0pt}case{\isacharunderscore}{\kern0pt}exE%
\isanewline%
}%
\SNIP{Hybrids-Paper-Statements:thm:gx-case-exE+1-1}{%
\isa{{\isasymlbrakk}\isaconst{gx{\isacharunderscore}{\kern0pt}empty}\ \isavar{sS}\ \isavar{sEq}\ \isavar{sMem}\ \isavar{sAll}\ \isavar{W}\ \isavar{HS}\ \isavar{ent}\ \isavar{sEmp}\ \isavar{xops}\ \isavar{xar}\ \isavar{XA}{\isacharsemicolon}{\kern0pt}\ {\isasymAnd}\isabound{{\isasympsi}}{\isachardot}{\kern0pt}\ \isabound{{\isasympsi}}\ {\isacharbar}{\kern0pt}{\isasymin}{\isacharbar}{\kern0pt}\ \isavar{{\isasymGamma}}\ {\isasymLongrightarrow}\ \isaconst{zf{\isacharunderscore}{\kern0pt}syntax{\isachardot}{\kern0pt}zz{\isacharunderscore}{\kern0pt}xwf}\ {\isasymlbrace}\isaconst{roNot}{\isasymrbrace}\ {\isasymlbrace}\isaconst{roOr}{\isasymrbrace}\ {\isasymlbrace}\isaconst{roEq}{\isasymrbrace}\ {\isadigit{1}}{\isadigit{0}}\ {\isadigit{1}}{\isadigit{1}}\ \isavar{xops}\ \isavar{xar}\ \isabound{{\isasympsi}}{\isacharsemicolon}{\kern0pt}\ \isaconst{zf{\isacharunderscore}{\kern0pt}syntax{\isachardot}{\kern0pt}zz{\isacharunderscore}{\kern0pt}xwf}\ {\isasymlbrace}\isaconst{roNot}{\isasymrbrace}\ {\isasymlbrace}\isaconst{roOr}{\isasymrbrace}\ {\isasymlbrace}\isaconst{roEq}{\isasymrbrace}\ {\isadigit{1}}{\isadigit{0}}\ {\isadigit{1}}{\isadigit{1}}\ \isavar{xops}\ \isavar{xar}\ \isavar{c}{\isacharsemicolon}{\kern0pt}\ \isaconst{gx{\isacharunderscore}{\kern0pt}set{\isachardot}{\kern0pt}gx{\isacharunderscore}{\kern0pt}J}\ \isavar{sS}\ \isavar{sEq}\ \isavar{sMem}\ \isavar{sAll}\ \isavar{ent}\ \isavar{xops}\ \isavar{xar}\ \isavar{XA}\ \isavar{{\isasymGamma}}\ {\isacharparenleft}{\kern0pt}\isactrlbold {\isasymnot}\isaconst{trm{\isacharunderscore}{\kern0pt}all{\isacharunderscore}{\kern0pt}prim{\isachardot}{\kern0pt}trmAll}\ {\isadigit{1}}{\isadigit{1}}\ {\isacharparenleft}{\kern0pt}\isactrlbold {\isasymnot}\isavar{b}{\isacharparenright}{\kern0pt}{\isacharparenright}{\kern0pt}{\isacharsemicolon}{\kern0pt}\ \isaconst{gx{\isacharunderscore}{\kern0pt}set{\isachardot}{\kern0pt}gx{\isacharunderscore}{\kern0pt}J}\ \isavar{sS}\ \isavar{sEq}\ \isavar{sMem}\ \isavar{sAll}\ \isavar{ent}\ \isavar{xops}\ \isavar{xar}\ \isavar{XA}\ {\isacharparenleft}{\kern0pt}\isavar{b}\ {\isasymtriangleright}\ {\isasymupharpoonleft}\isavar{{\isasymGamma}}{\isacharparenright}{\kern0pt}\ {\isacharparenleft}{\kern0pt}{\isasymupharpoonleft}\isavar{c}{\isacharparenright}{\kern0pt}{\isasymrbrakk}\ {\isasymLongrightarrow}\ \isaconst{gx{\isacharunderscore}{\kern0pt}set{\isachardot}{\kern0pt}gx{\isacharunderscore}{\kern0pt}J}\ \isavar{sS}\ \isavar{sEq}\ \isavar{sMem}\ \isavar{sAll}\ \isavar{ent}\ \isavar{xops}\ \isavar{xar}\ \isavar{XA}\ \isavar{{\isasymGamma}}\ \isavar{c}}%
}%
\SNIP{Hybrids-Paper-Statements:thm:gx-case-exI+1-0}{%
\isakeywordONE{thm}\isamarkupfalse%
\ gx{\isacharunderscore}{\kern0pt}case{\isacharunderscore}{\kern0pt}exI%
\isanewline%
}%
\SNIP{Hybrids-Paper-Statements:thm:gx-case-exI+1-1}{%
\isa{{\isasymlbrakk}\isaconst{gx{\isacharunderscore}{\kern0pt}empty}\ \isavar{sS}\ \isavar{sEq}\ \isavar{sMem}\ \isavar{sAll}\ \isavar{W}\ \isavar{HS}\ \isavar{ent}\ \isavar{sEmp}\ \isavar{xops}\ \isavar{xar}\ \isavar{XA}{\isacharsemicolon}{\kern0pt}\ \isaconst{zf{\isacharunderscore}{\kern0pt}syntax{\isachardot}{\kern0pt}zz{\isacharunderscore}{\kern0pt}xwf}\ {\isasymlbrace}\isaconst{roNot}{\isasymrbrace}\ {\isasymlbrace}\isaconst{roOr}{\isasymrbrace}\ {\isasymlbrace}\isaconst{roEq}{\isasymrbrace}\ {\isadigit{1}}{\isadigit{0}}\ {\isadigit{1}}{\isadigit{1}}\ \isavar{xops}\ \isavar{xar}\ \isavar{b}{\isacharsemicolon}{\kern0pt}\ \isaconst{zf{\isacharunderscore}{\kern0pt}syntax{\isachardot}{\kern0pt}zz{\isacharunderscore}{\kern0pt}xwf}\ {\isasymlbrace}\isaconst{roNot}{\isasymrbrace}\ {\isasymlbrace}\isaconst{roOr}{\isasymrbrace}\ {\isasymlbrace}\isaconst{roEq}{\isasymrbrace}\ {\isadigit{1}}{\isadigit{0}}\ {\isadigit{1}}{\isadigit{1}}\ \isavar{xops}\ \isavar{xar}\ {\isacharparenleft}{\kern0pt}\isaconst{binst}\ \isavar{a}\ \isavar{b}{\isacharparenright}{\kern0pt}{\isacharsemicolon}{\kern0pt}\ \isaconst{gx{\isacharunderscore}{\kern0pt}set{\isachardot}{\kern0pt}gx{\isacharunderscore}{\kern0pt}J}\ \isavar{sS}\ \isavar{sEq}\ \isavar{sMem}\ \isavar{sAll}\ \isavar{ent}\ \isavar{xops}\ \isavar{xar}\ \isavar{XA}\ \isavar{{\isasymGamma}}\ {\isacharparenleft}{\kern0pt}\isaconst{binst}\ \isavar{a}\ \isavar{b}{\isacharparenright}{\kern0pt}{\isasymrbrakk}\ {\isasymLongrightarrow}\ \isaconst{gx{\isacharunderscore}{\kern0pt}set{\isachardot}{\kern0pt}gx{\isacharunderscore}{\kern0pt}J}\ \isavar{sS}\ \isavar{sEq}\ \isavar{sMem}\ \isavar{sAll}\ \isavar{ent}\ \isavar{xops}\ \isavar{xar}\ \isavar{XA}\ \isavar{{\isasymGamma}}\ {\isacharparenleft}{\kern0pt}\isactrlbold {\isasymnot}\isaconst{trm{\isacharunderscore}{\kern0pt}all{\isacharunderscore}{\kern0pt}prim{\isachardot}{\kern0pt}trmAll}\ {\isadigit{1}}{\isadigit{1}}\ {\isacharparenleft}{\kern0pt}\isactrlbold {\isasymnot}\isavar{b}{\isacharparenright}{\kern0pt}{\isacharparenright}{\kern0pt}}%
}%
\SNIP{Hybrids-Paper-Statements:thm:gx-case-hyp+1-0}{%
\isakeywordONE{thm}\isamarkupfalse%
\ gx{\isacharunderscore}{\kern0pt}case{\isacharunderscore}{\kern0pt}hyp%
\isanewline%
}%
\SNIP{Hybrids-Paper-Statements:thm:gx-case-hyp+1-1}{%
\isa{\isaconst{gx{\isacharunderscore}{\kern0pt}empty}\ \isavar{sS}\ \isavar{sEq}\ \isavar{sMem}\ \isavar{sAll}\ \isavar{W}\ \isavar{HS}\ \isavar{ent}\ \isavar{sEmp}\ \isavar{xops}\ \isavar{xar}\ \isavar{XA}\ {\isasymLongrightarrow}\ \isaconst{gx{\isacharunderscore}{\kern0pt}set{\isachardot}{\kern0pt}gx{\isacharunderscore}{\kern0pt}J}\ \isavar{sS}\ \isavar{sEq}\ \isavar{sMem}\ \isavar{sAll}\ \isavar{ent}\ \isavar{xops}\ \isavar{xar}\ \isavar{XA}\ {\isacharparenleft}{\kern0pt}\isavar{a}\ {\isasymtriangleright}\ \isavar{{\isasymGamma}}{\isacharparenright}{\kern0pt}\ \isavar{a}}%
}%
\SNIP{Hybrids-Paper-Statements:thm:gx-case-negI+1-0}{%
\isakeywordONE{thm}\isamarkupfalse%
\ gx{\isacharunderscore}{\kern0pt}case{\isacharunderscore}{\kern0pt}negI%
\isanewline%
}%
\SNIP{Hybrids-Paper-Statements:thm:gx-case-negI+1-1}{%
\isa{{\isasymlbrakk}\isaconst{gx{\isacharunderscore}{\kern0pt}empty}\ \isavar{sS}\ \isavar{sEq}\ \isavar{sMem}\ \isavar{sAll}\ \isavar{W}\ \isavar{HS}\ \isavar{ent}\ \isavar{sEmp}\ \isavar{xops}\ \isavar{xar}\ \isavar{XA}{\isacharsemicolon}{\kern0pt}\ {\isasymAnd}\isabound{{\isasymDelta}}\ \isabound{X}{\isachardot}{\kern0pt}\ {\isasymlbrakk}\isaconst{wfcW}\ \isavar{W}\ \isabound{{\isasymDelta}}{\isacharsemicolon}{\kern0pt}\ \isaconst{gset{\isacharunderscore}{\kern0pt}sigW{\isachardot}{\kern0pt}gzTh}\ \isavar{sS}\ \isabound{X}\ {\isacharbar}{\kern0pt}{\isasymsubseteq}{\isacharbar}{\kern0pt}\ \isabound{{\isasymDelta}}{\isacharsemicolon}{\kern0pt}\ {\isasymAnd}\isabound{i}{\isachardot}{\kern0pt}\ \isaconst{free}\ \isabound{i}\ \isavar{a}\ {\isasymLongrightarrow}\ \isabound{i}\ {\isacharbar}{\kern0pt}{\isasymin}{\isacharbar}{\kern0pt}\ \isabound{X}{\isasymrbrakk}\ {\isasymLongrightarrow}\ \isavar{ent}\ \isabound{{\isasymDelta}}\ {\isacharparenleft}{\kern0pt}\isaconst{gset{\isacharunderscore}{\kern0pt}ops{\isachardot}{\kern0pt}gx{\isacharunderscore}{\kern0pt}tr}\ \isavar{sEq}\ \isavar{sMem}\ \isavar{sAll}\ \isavar{xops}\ \isavar{xar}\ \isavar{XA}\ \isavar{a}\ \isactrlbold B{\isacharparenright}{\kern0pt}{\isacharsemicolon}{\kern0pt}\ \isaconst{gx{\isacharunderscore}{\kern0pt}set{\isachardot}{\kern0pt}gx{\isacharunderscore}{\kern0pt}J}\ \isavar{sS}\ \isavar{sEq}\ \isavar{sMem}\ \isavar{sAll}\ \isavar{ent}\ \isavar{xops}\ \isavar{xar}\ \isavar{XA}\ {\isacharparenleft}{\kern0pt}\isavar{a}\ {\isasymtriangleright}\ \isavar{{\isasymGamma}}{\isacharparenright}{\kern0pt}\ \isavar{b}{\isacharsemicolon}{\kern0pt}\ \isaconst{gx{\isacharunderscore}{\kern0pt}set{\isachardot}{\kern0pt}gx{\isacharunderscore}{\kern0pt}J}\ \isavar{sS}\ \isavar{sEq}\ \isavar{sMem}\ \isavar{sAll}\ \isavar{ent}\ \isavar{xops}\ \isavar{xar}\ \isavar{XA}\ {\isacharparenleft}{\kern0pt}\isavar{a}\ {\isasymtriangleright}\ \isavar{{\isasymGamma}}{\isacharparenright}{\kern0pt}\ {\isacharparenleft}{\kern0pt}\isactrlbold {\isasymnot}\isavar{b}{\isacharparenright}{\kern0pt}{\isasymrbrakk}\ {\isasymLongrightarrow}\ \isaconst{gx{\isacharunderscore}{\kern0pt}set{\isachardot}{\kern0pt}gx{\isacharunderscore}{\kern0pt}J}\ \isavar{sS}\ \isavar{sEq}\ \isavar{sMem}\ \isavar{sAll}\ \isavar{ent}\ \isavar{xops}\ \isavar{xar}\ \isavar{XA}\ \isavar{{\isasymGamma}}\ {\isacharparenleft}{\kern0pt}\isactrlbold {\isasymnot}\isavar{a}{\isacharparenright}{\kern0pt}}%
}%
\SNIP{Hybrids-Paper-Statements:thm:gx-case-subs+1-0}{%
\isakeywordONE{thm}\isamarkupfalse%
\ gx{\isacharunderscore}{\kern0pt}case{\isacharunderscore}{\kern0pt}subs%
\isanewline%
}%
\SNIP{Hybrids-Paper-Statements:thm:gx-case-subs+1-1}{%
\isa{{\isasymlbrakk}\isaconst{gx{\isacharunderscore}{\kern0pt}empty}\ \isavar{sS}\ \isavar{sEq}\ \isavar{sMem}\ \isavar{sAll}\ \isavar{W}\ \isavar{HS}\ \isavar{ent}\ \isavar{sEmp}\ \isavar{xops}\ \isavar{xar}\ \isavar{XA}{\isacharsemicolon}{\kern0pt}\ \isaconst{zf{\isacharunderscore}{\kern0pt}syntax{\isachardot}{\kern0pt}zz{\isacharunderscore}{\kern0pt}xwf}\ {\isasymlbrace}\isaconst{roNot}{\isasymrbrace}\ {\isasymlbrace}\isaconst{roOr}{\isasymrbrace}\ {\isasymlbrace}\isaconst{roEq}{\isasymrbrace}\ {\isadigit{1}}{\isadigit{0}}\ {\isadigit{1}}{\isadigit{1}}\ \isavar{xops}\ \isavar{xar}\ \isavar{c}{\isacharsemicolon}{\kern0pt}\ {\isasymAnd}\isabound{{\isasympsi}}{\isachardot}{\kern0pt}\ \isabound{{\isasympsi}}\ {\isacharbar}{\kern0pt}{\isasymin}{\isacharbar}{\kern0pt}\ \isavar{{\isasymGamma}}\ {\isasymLongrightarrow}\ \isaconst{zf{\isacharunderscore}{\kern0pt}syntax{\isachardot}{\kern0pt}zz{\isacharunderscore}{\kern0pt}xwf}\ {\isasymlbrace}\isaconst{roNot}{\isasymrbrace}\ {\isasymlbrace}\isaconst{roOr}{\isasymrbrace}\ {\isasymlbrace}\isaconst{roEq}{\isasymrbrace}\ {\isadigit{1}}{\isadigit{0}}\ {\isadigit{1}}{\isadigit{1}}\ \isavar{xops}\ \isavar{xar}\ \isabound{{\isasympsi}}{\isacharsemicolon}{\kern0pt}\ \isaconst{zf{\isacharunderscore}{\kern0pt}syntax{\isachardot}{\kern0pt}zz{\isacharunderscore}{\kern0pt}xwf}\ {\isasymlbrace}\isaconst{roNot}{\isasymrbrace}\ {\isasymlbrace}\isaconst{roOr}{\isasymrbrace}\ {\isasymlbrace}\isaconst{roEq}{\isasymrbrace}\ {\isadigit{1}}{\isadigit{0}}\ {\isadigit{1}}{\isadigit{1}}\ \isavar{xops}\ \isavar{xar}\ {\isacharparenleft}{\kern0pt}\isavar{M}\ {\isasymdownharpoonright}\ \isavar{c}{\isacharparenright}{\kern0pt}{\isacharsemicolon}{\kern0pt}\ {\isasymAnd}\isabound{{\isasympsi}}{\isachardot}{\kern0pt}\ \isabound{{\isasympsi}}\ {\isacharbar}{\kern0pt}{\isasymin}{\isacharbar}{\kern0pt}\ \isavar{{\isasymGamma}}\ {\isasymLongrightarrow}\ \isaconst{zf{\isacharunderscore}{\kern0pt}syntax{\isachardot}{\kern0pt}zz{\isacharunderscore}{\kern0pt}xwf}\ {\isasymlbrace}\isaconst{roNot}{\isasymrbrace}\ {\isasymlbrace}\isaconst{roOr}{\isasymrbrace}\ {\isasymlbrace}\isaconst{roEq}{\isasymrbrace}\ {\isadigit{1}}{\isadigit{0}}\ {\isadigit{1}}{\isadigit{1}}\ \isavar{xops}\ \isavar{xar}\ {\isacharparenleft}{\kern0pt}\isavar{M}\ {\isasymdownharpoonright}\ \isabound{{\isasympsi}}{\isacharparenright}{\kern0pt}{\isacharsemicolon}{\kern0pt}\ \isaconst{gx{\isacharunderscore}{\kern0pt}set{\isachardot}{\kern0pt}gx{\isacharunderscore}{\kern0pt}J}\ \isavar{sS}\ \isavar{sEq}\ \isavar{sMem}\ \isavar{sAll}\ \isavar{ent}\ \isavar{xops}\ \isavar{xar}\ \isavar{XA}\ \isavar{{\isasymGamma}}\ \isavar{c}{\isasymrbrakk}\ {\isasymLongrightarrow}\ \isaconst{gx{\isacharunderscore}{\kern0pt}set{\isachardot}{\kern0pt}gx{\isacharunderscore}{\kern0pt}J}\ \isavar{sS}\ \isavar{sEq}\ \isavar{sMem}\ \isavar{sAll}\ \isavar{ent}\ \isavar{xops}\ \isavar{xar}\ \isavar{XA}\ {\isacharparenleft}{\kern0pt}\isavar{M}\ {\isasymdownharpoonright}\ \isavar{{\isasymGamma}}{\isacharparenright}{\kern0pt}\ {\isacharparenleft}{\kern0pt}\isavar{M}\ {\isasymdownharpoonright}\ \isavar{c}{\isacharparenright}{\kern0pt}}%
}%
\SNIP{Hybrids-Paper-Statements:thm:gx-case-wk1+1-0}{%
\isakeywordONE{thm}\isamarkupfalse%
\ gx{\isacharunderscore}{\kern0pt}case{\isacharunderscore}{\kern0pt}wk{\isadigit{1}}%
\isanewline%
}%
\SNIP{Hybrids-Paper-Statements:thm:gx-case-wk1+1-1}{%
\isa{{\isasymlbrakk}\isaconst{gx{\isacharunderscore}{\kern0pt}empty}\ \isavar{sS}\ \isavar{sEq}\ \isavar{sMem}\ \isavar{sAll}\ \isavar{W}\ \isavar{HS}\ \isavar{ent}\ \isavar{sEmp}\ \isavar{xops}\ \isavar{xar}\ \isavar{XA}{\isacharsemicolon}{\kern0pt}\ \isaconst{gx{\isacharunderscore}{\kern0pt}set{\isachardot}{\kern0pt}gx{\isacharunderscore}{\kern0pt}J}\ \isavar{sS}\ \isavar{sEq}\ \isavar{sMem}\ \isavar{sAll}\ \isavar{ent}\ \isavar{xops}\ \isavar{xar}\ \isavar{XA}\ \isavar{{\isasymGamma}}\ \isavar{c}{\isasymrbrakk}\ {\isasymLongrightarrow}\ \isaconst{gx{\isacharunderscore}{\kern0pt}set{\isachardot}{\kern0pt}gx{\isacharunderscore}{\kern0pt}J}\ \isavar{sS}\ \isavar{sEq}\ \isavar{sMem}\ \isavar{sAll}\ \isavar{ent}\ \isavar{xops}\ \isavar{xar}\ \isavar{XA}\ {\isacharparenleft}{\kern0pt}\isavar{a}\ {\isasymtriangleright}\ \isavar{{\isasymGamma}}{\isacharparenright}{\kern0pt}\ \isavar{c}}%
}%
\SNIP{Hybrids-Paper-Statements:thm:gx-zder-embed+1-0}{%
\isakeywordONE{thm}\isamarkupfalse%
\ gx{\isacharunderscore}{\kern0pt}zder{\isacharunderscore}{\kern0pt}embed%
\isanewline%
}%
\SNIP{Hybrids-Paper-Statements:thm:gx-zder-embed+1-1}{%
\isa{{\isasymlbrakk}\isaconst{gx{\isacharunderscore}{\kern0pt}empty}\ \isavar{sS}\ \isavar{sEq}\ \isavar{sMem}\ \isavar{sAll}\ \isavar{W}\ \isavar{HS}\ \isavar{ent}\ \isavar{sEmp}\ \isavar{xops}\ \isavar{xar}\ \isavar{XA}{\isacharsemicolon}{\kern0pt}\ {\isasymAnd}\isabound{a}\ \isabound{{\isasymDelta}}\ \isabound{X}{\isachardot}{\kern0pt}\ {\isasymlbrakk}\isavar{Dn}\ \isabound{a}{\isacharsemicolon}{\kern0pt}\ \isaconst{zf{\isacharunderscore}{\kern0pt}syntax{\isachardot}{\kern0pt}zz{\isacharunderscore}{\kern0pt}xwf}\ {\isasymlbrace}\isaconst{roNot}{\isasymrbrace}\ {\isasymlbrace}\isaconst{roOr}{\isasymrbrace}\ {\isasymlbrace}\isaconst{roEq}{\isasymrbrace}\ {\isadigit{1}}{\isadigit{0}}\ {\isadigit{1}}{\isadigit{1}}\ \isavar{xops}\ \isavar{xar}\ \isabound{a}{\isacharsemicolon}{\kern0pt}\ \isaconst{wfcW}\ \isavar{W}\ \isabound{{\isasymDelta}}{\isacharsemicolon}{\kern0pt}\ \isaconst{gset{\isacharunderscore}{\kern0pt}sigW{\isachardot}{\kern0pt}gzTh}\ \isavar{sS}\ \isabound{X}\ {\isacharbar}{\kern0pt}{\isasymsubseteq}{\isacharbar}{\kern0pt}\ \isabound{{\isasymDelta}}{\isacharsemicolon}{\kern0pt}\ {\isasymAnd}\isabound{i}{\isachardot}{\kern0pt}\ \isaconst{free}\ \isabound{i}\ \isabound{a}\ {\isasymLongrightarrow}\ \isabound{i}\ {\isacharbar}{\kern0pt}{\isasymin}{\isacharbar}{\kern0pt}\ \isabound{X}{\isasymrbrakk}\ {\isasymLongrightarrow}\ \isavar{ent}\ \isabound{{\isasymDelta}}\ {\isacharparenleft}{\kern0pt}\isaconst{gset{\isacharunderscore}{\kern0pt}ops{\isachardot}{\kern0pt}gx{\isacharunderscore}{\kern0pt}tr}\ \isavar{sEq}\ \isavar{sMem}\ \isavar{sAll}\ \isavar{xops}\ \isavar{xar}\ \isavar{XA}\ \isabound{a}\ \isactrlbold B{\isacharparenright}{\kern0pt}{\isacharsemicolon}{\kern0pt}\ {\isasymAnd}\isabound{c{\isacharprime}{\kern0pt}}\ \isabound{{\isasymGamma}{\isacharprime}{\kern0pt}}{\isachardot}{\kern0pt}\ {\isasymlbrakk}\isavar{AxP}\ \isabound{c{\isacharprime}{\kern0pt}}{\isacharsemicolon}{\kern0pt}\ \isaconst{zf{\isacharunderscore}{\kern0pt}syntax{\isachardot}{\kern0pt}zz{\isacharunderscore}{\kern0pt}xwf}\ {\isasymlbrace}\isaconst{roNot}{\isasymrbrace}\ {\isasymlbrace}\isaconst{roOr}{\isasymrbrace}\ {\isasymlbrace}\isaconst{roEq}{\isasymrbrace}\ {\isadigit{1}}{\isadigit{0}}\ {\isadigit{1}}{\isadigit{1}}\ \isavar{xops}\ \isavar{xar}\ \isabound{c{\isacharprime}{\kern0pt}}{\isasymrbrakk}\ {\isasymLongrightarrow}\ \isaconst{gx{\isacharunderscore}{\kern0pt}set{\isachardot}{\kern0pt}gx{\isacharunderscore}{\kern0pt}J}\ \isavar{sS}\ \isavar{sEq}\ \isavar{sMem}\ \isavar{sAll}\ \isavar{ent}\ \isavar{xops}\ \isavar{xar}\ \isavar{XA}\ \isabound{{\isasymGamma}{\isacharprime}{\kern0pt}}\ \isabound{c{\isacharprime}{\kern0pt}}{\isacharsemicolon}{\kern0pt}\ \isaconst{prf{\isacharunderscore}{\kern0pt}derives{\isachardot}{\kern0pt}valid}\ {\isacharparenleft}{\kern0pt}\isaconst{gx{\isacharunderscore}{\kern0pt}zder}\ \isavar{Dn}\ \isavar{AxP}{\isacharparenright}{\kern0pt}\ \isavar{P}{\isacharsemicolon}{\kern0pt}\ \isaconst{zf{\isacharunderscore}{\kern0pt}syntax{\isachardot}{\kern0pt}zz{\isacharunderscore}{\kern0pt}xwf{\isacharunderscore}{\kern0pt}prf}\ {\isasymlbrace}\isaconst{roNot}{\isasymrbrace}\ {\isasymlbrace}\isaconst{roOr}{\isasymrbrace}\ {\isasymlbrace}\isaconst{roEq}{\isasymrbrace}\ {\isadigit{1}}{\isadigit{0}}\ {\isadigit{1}}{\isadigit{1}}\ \isavar{xops}\ \isavar{xar}\ \isavar{P}{\isacharsemicolon}{\kern0pt}\ \isavar{P}\ {\isasymC}{\isasymlbrakk}\isavar{{\isasymGamma}}\ {\isasymturnstile}\ \isavar{c}{\isasymrbrakk}{\isasymrbrakk}\ {\isasymLongrightarrow}\ \isaconst{gx{\isacharunderscore}{\kern0pt}set{\isachardot}{\kern0pt}gx{\isacharunderscore}{\kern0pt}J}\ \isavar{sS}\ \isavar{sEq}\ \isavar{sMem}\ \isavar{sAll}\ \isavar{ent}\ \isavar{xops}\ \isavar{xar}\ \isavar{XA}\ \isavar{{\isasymGamma}}\ \isavar{c}}%
}%
\SNIP{Hybrids-Paper-Statements:thm:gx-zder-step+1-0}{%
\isakeywordONE{thm}\isamarkupfalse%
\ gx{\isacharunderscore}{\kern0pt}zder{\isacharunderscore}{\kern0pt}step%
\isanewline%
}%
\SNIP{Hybrids-Paper-Statements:thm:gx-zder-step+1-1}{%
\isa{{\isasymlbrakk}\isaconst{gx{\isacharunderscore}{\kern0pt}empty}\ \isavar{sS}\ \isavar{sEq}\ \isavar{sMem}\ \isavar{sAll}\ \isavar{W}\ \isavar{HS}\ \isavar{ent}\ \isavar{sEmp}\ \isavar{xops}\ \isavar{xar}\ \isavar{XA}{\isacharsemicolon}{\kern0pt}\ {\isasymAnd}\isabound{a}\ \isabound{{\isasymDelta}}\ \isabound{X}{\isachardot}{\kern0pt}\ {\isasymlbrakk}\isavar{Dn}\ \isabound{a}{\isacharsemicolon}{\kern0pt}\ \isaconst{zf{\isacharunderscore}{\kern0pt}syntax{\isachardot}{\kern0pt}zz{\isacharunderscore}{\kern0pt}xwf}\ {\isasymlbrace}\isaconst{roNot}{\isasymrbrace}\ {\isasymlbrace}\isaconst{roOr}{\isasymrbrace}\ {\isasymlbrace}\isaconst{roEq}{\isasymrbrace}\ {\isadigit{1}}{\isadigit{0}}\ {\isadigit{1}}{\isadigit{1}}\ \isavar{xops}\ \isavar{xar}\ \isabound{a}{\isacharsemicolon}{\kern0pt}\ \isaconst{wfcW}\ \isavar{W}\ \isabound{{\isasymDelta}}{\isacharsemicolon}{\kern0pt}\ \isaconst{gset{\isacharunderscore}{\kern0pt}sigW{\isachardot}{\kern0pt}gzTh}\ \isavar{sS}\ \isabound{X}\ {\isacharbar}{\kern0pt}{\isasymsubseteq}{\isacharbar}{\kern0pt}\ \isabound{{\isasymDelta}}{\isacharsemicolon}{\kern0pt}\ {\isasymAnd}\isabound{i}{\isachardot}{\kern0pt}\ \isaconst{free}\ \isabound{i}\ \isabound{a}\ {\isasymLongrightarrow}\ \isabound{i}\ {\isacharbar}{\kern0pt}{\isasymin}{\isacharbar}{\kern0pt}\ \isabound{X}{\isasymrbrakk}\ {\isasymLongrightarrow}\ \isavar{ent}\ \isabound{{\isasymDelta}}\ {\isacharparenleft}{\kern0pt}\isaconst{gset{\isacharunderscore}{\kern0pt}ops{\isachardot}{\kern0pt}gx{\isacharunderscore}{\kern0pt}tr}\ \isavar{sEq}\ \isavar{sMem}\ \isavar{sAll}\ \isavar{xops}\ \isavar{xar}\ \isavar{XA}\ \isabound{a}\ \isactrlbold B{\isacharparenright}{\kern0pt}{\isacharsemicolon}{\kern0pt}\ {\isasymAnd}\isabound{c{\isacharprime}{\kern0pt}}\ \isabound{{\isasymGamma}{\isacharprime}{\kern0pt}}{\isachardot}{\kern0pt}\ {\isasymlbrakk}\isavar{AxP}\ \isabound{c{\isacharprime}{\kern0pt}}{\isacharsemicolon}{\kern0pt}\ \isaconst{zf{\isacharunderscore}{\kern0pt}syntax{\isachardot}{\kern0pt}zz{\isacharunderscore}{\kern0pt}xwf}\ {\isasymlbrace}\isaconst{roNot}{\isasymrbrace}\ {\isasymlbrace}\isaconst{roOr}{\isasymrbrace}\ {\isasymlbrace}\isaconst{roEq}{\isasymrbrace}\ {\isadigit{1}}{\isadigit{0}}\ {\isadigit{1}}{\isadigit{1}}\ \isavar{xops}\ \isavar{xar}\ \isabound{c{\isacharprime}{\kern0pt}}{\isasymrbrakk}\ {\isasymLongrightarrow}\ \isaconst{gx{\isacharunderscore}{\kern0pt}set{\isachardot}{\kern0pt}gx{\isacharunderscore}{\kern0pt}J}\ \isavar{sS}\ \isavar{sEq}\ \isavar{sMem}\ \isavar{sAll}\ \isavar{ent}\ \isavar{xops}\ \isavar{xar}\ \isavar{XA}\ \isabound{{\isasymGamma}{\isacharprime}{\kern0pt}}\ \isabound{c{\isacharprime}{\kern0pt}}{\isacharsemicolon}{\kern0pt}\ \isaconst{gx{\isacharunderscore}{\kern0pt}zder}\ \isavar{Dn}\ \isavar{AxP}\ \isavar{P}\ \isavar{{\isasymGamma}}\ \isavar{c}{\isacharsemicolon}{\kern0pt}\ \isaconst{zf{\isacharunderscore}{\kern0pt}syntax{\isachardot}{\kern0pt}zz{\isacharunderscore}{\kern0pt}xwf{\isacharunderscore}{\kern0pt}prf}\ {\isasymlbrace}\isaconst{roNot}{\isasymrbrace}\ {\isasymlbrace}\isaconst{roOr}{\isasymrbrace}\ {\isasymlbrace}\isaconst{roEq}{\isasymrbrace}\ {\isadigit{1}}{\isadigit{0}}\ {\isadigit{1}}{\isadigit{1}}\ \isavar{xops}\ \isavar{xar}\ \isavar{P}{\isacharsemicolon}{\kern0pt}\ {\isasymAnd}\isabound{{\isasymGamma}{\isacharprime}{\kern0pt}}\ \isabound{c{\isacharprime}{\kern0pt}}{\isachardot}{\kern0pt}\ \isavar{P}\ {\isasymC}{\isasymlbrakk}\isabound{{\isasymGamma}{\isacharprime}{\kern0pt}}\ {\isasymturnstile}\ \isabound{c{\isacharprime}{\kern0pt}}{\isasymrbrakk}\ {\isasymLongrightarrow}\ \isaconst{gx{\isacharunderscore}{\kern0pt}set{\isachardot}{\kern0pt}gx{\isacharunderscore}{\kern0pt}J}\ \isavar{sS}\ \isavar{sEq}\ \isavar{sMem}\ \isavar{sAll}\ \isavar{ent}\ \isavar{xops}\ \isavar{xar}\ \isavar{XA}\ \isabound{{\isasymGamma}{\isacharprime}{\kern0pt}}\ \isabound{c{\isacharprime}{\kern0pt}}{\isacharsemicolon}{\kern0pt}\ {\isasymAnd}\isabound{{\isasympsi}}{\isachardot}{\kern0pt}\ \isabound{{\isasympsi}}\ {\isacharbar}{\kern0pt}{\isasymin}{\isacharbar}{\kern0pt}\ \isavar{{\isasymGamma}}\ {\isasymLongrightarrow}\ \isaconst{zf{\isacharunderscore}{\kern0pt}syntax{\isachardot}{\kern0pt}zz{\isacharunderscore}{\kern0pt}xwf}\ {\isasymlbrace}\isaconst{roNot}{\isasymrbrace}\ {\isasymlbrace}\isaconst{roOr}{\isasymrbrace}\ {\isasymlbrace}\isaconst{roEq}{\isasymrbrace}\ {\isadigit{1}}{\isadigit{0}}\ {\isadigit{1}}{\isadigit{1}}\ \isavar{xops}\ \isavar{xar}\ \isabound{{\isasympsi}}{\isacharsemicolon}{\kern0pt}\ \isaconst{zf{\isacharunderscore}{\kern0pt}syntax{\isachardot}{\kern0pt}zz{\isacharunderscore}{\kern0pt}xwf}\ {\isasymlbrace}\isaconst{roNot}{\isasymrbrace}\ {\isasymlbrace}\isaconst{roOr}{\isasymrbrace}\ {\isasymlbrace}\isaconst{roEq}{\isasymrbrace}\ {\isadigit{1}}{\isadigit{0}}\ {\isadigit{1}}{\isadigit{1}}\ \isavar{xops}\ \isavar{xar}\ \isavar{c}{\isasymrbrakk}\ {\isasymLongrightarrow}\ \isaconst{gx{\isacharunderscore}{\kern0pt}set{\isachardot}{\kern0pt}gx{\isacharunderscore}{\kern0pt}J}\ \isavar{sS}\ \isavar{sEq}\ \isavar{sMem}\ \isavar{sAll}\ \isavar{ent}\ \isavar{xops}\ \isavar{xar}\ \isavar{XA}\ \isavar{{\isasymGamma}}\ \isavar{c}}%
}%
\SNIP{Hybrids-Paper-Statements:context:gx-set+1-0}{%
\isakeywordONE{context}\isamarkupfalse%
\ gx{\isacharunderscore}{\kern0pt}set%
}%
\SNIP{Hybrids-Paper-Statements:thm:gx-XD-D+1-0}{%
\isakeywordONE{thm}\isamarkupfalse%
\ gx{\isacharunderscore}{\kern0pt}XD{\isacharunderscore}{\kern0pt}D%
\isanewline%
}%
\SNIP{Hybrids-Paper-Statements:thm:gx-XD-D+1-1}{%
\isa{{\isasymlbrakk}\isaconst{gx{\isacharunderscore}{\kern0pt}set}\ \isavar{sS}\ \isavar{sEq}\ \isavar{sMem}\ \isavar{sAll}\ \isavar{W}\ \isavar{HS}\ \isavar{ent}\ \isavar{xops}\ \isavar{xar}\ \isavar{XA}{\isacharsemicolon}{\kern0pt}\ \isaconst{gx{\isacharunderscore}{\kern0pt}set{\isachardot}{\kern0pt}gx{\isacharunderscore}{\kern0pt}XD}\ \isavar{sS}\ \isavar{W}\ \isavar{ent}\ \isavar{xops}\ \isavar{xar}\ \isavar{XA}\ \isavar{{\isasymGamma}\isactrlsub {\isadigit{0}}}{\isacharsemicolon}{\kern0pt}\ \isaconst{wfcW}\ \isavar{W}\ \isavar{{\isasymDelta}}{\isacharsemicolon}{\kern0pt}\ {\isasymAnd}\isabound{{\isasympsi}}{\isachardot}{\kern0pt}\ \isavar{ent}\ \isavar{{\isasymGamma}\isactrlsub {\isadigit{0}}}\ \isabound{{\isasympsi}}\ {\isasymLongrightarrow}\ \isavar{ent}\ \isavar{{\isasymDelta}}\ \isabound{{\isasympsi}}{\isacharsemicolon}{\kern0pt}\ \isavar{op}\ {\isasymin}\ \isavar{xops}{\isacharsemicolon}{\kern0pt}\ \isaconst{length}\ \isavar{ts}\ {\isacharequal}{\kern0pt}\ \isavar{xar}\ \isavar{op}{\isacharsemicolon}{\kern0pt}\ {\isasymAnd}\isabound{t}{\isachardot}{\kern0pt}\ \isabound{t}\ {\isasymin}\ \isaconst{set}\ \isavar{ts}\ {\isasymLongrightarrow}\ \isavar{ent}\ \isavar{{\isasymDelta}}\ {\isacharparenleft}{\kern0pt}\isavar{sS}\ \isabound{t}{\isacharparenright}{\kern0pt}{\isasymrbrakk}\ {\isasymLongrightarrow}\ \isavar{ent}\ \isavar{{\isasymDelta}}\ {\isacharparenleft}{\kern0pt}\isavar{XA}\ \isavar{op}\ \isavar{ts}\ \isactrlbold B{\isacharparenright}{\kern0pt}}%
}%
\SNIP{Hybrids-Paper-Statements:thm:gx-inst-subs+1-0}{%
\isakeywordONE{thm}\isamarkupfalse%
\ gx{\isacharunderscore}{\kern0pt}inst{\isacharunderscore}{\kern0pt}subs%
\isanewline%
}%
\SNIP{Hybrids-Paper-Statements:thm:gx-inst-subs+1-1}{%
\isa{{\isasymlbrakk}\isaconst{gx{\isacharunderscore}{\kern0pt}set}\ \isavar{sS}\ \isavar{sEq}\ \isavar{sMem}\ \isavar{sAll}\ \isavar{W}\ \isavar{HS}\ \isavar{ent}\ \isavar{xops}\ \isavar{xar}\ \isavar{XA}{\isacharsemicolon}{\kern0pt}\ \isaconst{gset{\isacharunderscore}{\kern0pt}ops{\isachardot}{\kern0pt}pure{\isacharunderscore}{\kern0pt}fmX}\ \isavar{sEq}\ \isavar{sMem}\ \isavar{sAll}\ \isavar{xops}\ \isavar{xar}\ \isavar{XA}\ {\isacharparenleft}{\kern0pt}\isaconst{Suc}\ {\isacharparenleft}{\kern0pt}\isaconst{Suc}\ \isavar{k}{\isacharparenright}{\kern0pt}{\isacharparenright}{\kern0pt}\ \isavar{{\isasympsi}}{\isacharsemicolon}{\kern0pt}\ \isavar{ent}\ \isavar{{\isasymDelta}}\ {\isacharparenleft}{\kern0pt}\isavar{sEq}\ \isavar{a}\ \isavar{b}{\isacharparenright}{\kern0pt}{\isacharsemicolon}{\kern0pt}\ \isavar{ent}\ \isavar{{\isasymDelta}}\ {\isacharparenleft}{\kern0pt}\isaconst{gzms}\ {\isacharbrackleft}{\kern0pt}\isavar{u}{\isacharcomma}{\kern0pt}\ \isavar{a}{\isacharbrackright}{\kern0pt}\ {\isasymdownharpoonleft}\ \isavar{{\isasympsi}}{\isacharparenright}{\kern0pt}{\isacharsemicolon}{\kern0pt}\ \isavar{W}\ \isavar{u}{\isasymrbrakk}\ {\isasymLongrightarrow}\ \isavar{ent}\ \isavar{{\isasymDelta}}\ {\isacharparenleft}{\kern0pt}\isaconst{gzms}\ {\isacharbrackleft}{\kern0pt}\isavar{u}{\isacharcomma}{\kern0pt}\ \isavar{b}{\isacharbrackright}{\kern0pt}\ {\isasymdownharpoonleft}\ \isavar{{\isasympsi}}{\isacharparenright}{\kern0pt}}%
}%
\SNIP{Hybrids-Paper-Statements:context:gx-core+1-0}{%
\isakeywordONE{context}\isamarkupfalse%
\ gx{\isacharunderscore}{\kern0pt}core%
}%
\SNIP{Hybrids-Paper-Statements:thm:gx-ax-rep+1-0}{%
\isakeywordONE{thm}\isamarkupfalse%
\ gx{\isacharunderscore}{\kern0pt}ax{\isacharunderscore}{\kern0pt}rep%
\isanewline%
}%
\SNIP{Hybrids-Paper-Statements:thm:gx-ax-rep+1-1}{%
\isa{{\isasymlbrakk}\isaconst{gx{\isacharunderscore}{\kern0pt}core}\ \isavar{sS}\ \isavar{sEq}\ \isavar{sMem}\ \isavar{sAll}\ \isavar{W}\ \isavar{HS}\ \isavar{ent}\ \isavar{sEmp}\ \isavar{sPair}\ \isavar{sUni}\ \isavar{sPow}\ \isavar{sSep}\ \isavar{sRep}\ \isavar{sCh}\ \isavar{xops}\ \isavar{xar}\ \isavar{XA}{\isacharsemicolon}{\kern0pt}\ \isaconst{zf{\isacharunderscore}{\kern0pt}syntax{\isachardot}{\kern0pt}zz{\isacharunderscore}{\kern0pt}xwf}\ {\isasymlbrace}\isaconst{roNot}{\isasymrbrace}\ {\isasymlbrace}\isaconst{roOr}{\isasymrbrace}\ {\isasymlbrace}\isaconst{roEq}{\isasymrbrace}\ {\isadigit{1}}{\isadigit{0}}\ {\isadigit{1}}{\isadigit{1}}\ \isavar{xops}\ \isavar{xar}\ {\isacharparenleft}{\kern0pt}\isaconst{zf{\isacharunderscore}{\kern0pt}syntax{\isachardot}{\kern0pt}zf{\isacharunderscore}{\kern0pt}rep}\ {\isasymlbrace}\isaconst{roNot}{\isasymrbrace}\ {\isasymlbrace}\isaconst{roOr}{\isasymrbrace}\ {\isasymlbrace}\isaconst{roEq}{\isasymrbrace}\ {\isadigit{1}}{\isadigit{0}}\ {\isadigit{1}}{\isadigit{1}}\ \isavar{{\isasymphi}}{\isacharparenright}{\kern0pt}{\isacharsemicolon}{\kern0pt}\ \isaconst{gx{\isacharunderscore}{\kern0pt}set{\isachardot}{\kern0pt}gx{\isacharunderscore}{\kern0pt}XD}\ \isavar{sS}\ \isavar{W}\ \isavar{ent}\ \isavar{xops}\ \isavar{xar}\ \isavar{XA}\ {\isacharbraceleft}{\kern0pt}{\isacharbar}{\kern0pt}{\isacharbar}{\kern0pt}{\isacharbraceright}{\kern0pt}{\isasymrbrakk}\ {\isasymLongrightarrow}\ \isaconst{gx{\isacharunderscore}{\kern0pt}set{\isachardot}{\kern0pt}gx{\isacharunderscore}{\kern0pt}J}\ \isavar{sS}\ \isavar{sEq}\ \isavar{sMem}\ \isavar{sAll}\ \isavar{ent}\ \isavar{xops}\ \isavar{xar}\ \isavar{XA}\ \isavar{{\isasymGamma}}\ {\isacharparenleft}{\kern0pt}\isaconst{zf{\isacharunderscore}{\kern0pt}syntax{\isachardot}{\kern0pt}zf{\isacharunderscore}{\kern0pt}rep}\ {\isasymlbrace}\isaconst{roNot}{\isasymrbrace}\ {\isasymlbrace}\isaconst{roOr}{\isasymrbrace}\ {\isasymlbrace}\isaconst{roEq}{\isasymrbrace}\ {\isadigit{1}}{\isadigit{0}}\ {\isadigit{1}}{\isadigit{1}}\ \isavar{{\isasymphi}}{\isacharparenright}{\kern0pt}}%
}%
\SNIP{Hybrids-Paper-Statements:thm:gx-rep-inst+1-0}{%
\isakeywordONE{thm}\isamarkupfalse%
\ gx{\isacharunderscore}{\kern0pt}rep{\isacharunderscore}{\kern0pt}inst%
\isanewline%
}%
\SNIP{Hybrids-Paper-Statements:thm:gx-rep-inst+1-1}{%
\isa{{\isasymlbrakk}\isaconst{gx{\isacharunderscore}{\kern0pt}core}\ \isavar{sS}\ \isavar{sEq}\ \isavar{sMem}\ \isavar{sAll}\ \isavar{W}\ \isavar{HS}\ \isavar{ent}\ \isavar{sEmp}\ \isavar{sPair}\ \isavar{sUni}\ \isavar{sPow}\ \isavar{sSep}\ \isavar{sRep}\ \isavar{sCh}\ \isavar{xops}\ \isavar{xar}\ \isavar{XA}{\isacharsemicolon}{\kern0pt}\ \isaconst{wfcW}\ \isavar{W}\ \isavar{{\isasymGamma}}{\isacharsemicolon}{\kern0pt}\ \isaconst{gset{\isacharunderscore}{\kern0pt}ops{\isachardot}{\kern0pt}pure{\isacharunderscore}{\kern0pt}fmX}\ \isavar{sEq}\ \isavar{sMem}\ \isavar{sAll}\ \isavar{xops}\ \isavar{xar}\ \isavar{XA}\ {\isacharparenleft}{\kern0pt}\isaconst{Suc}\ {\isacharparenleft}{\kern0pt}\isaconst{Suc}\ \isavar{k}{\isacharparenright}{\kern0pt}{\isacharparenright}{\kern0pt}\ \isavar{{\isasympsi}}{\isacharsemicolon}{\kern0pt}\ {\isasymAnd}\isabound{i}{\isachardot}{\kern0pt}\ \isabound{i}\ {\isacharless}{\kern0pt}\ \isavar{k}\ {\isasymLongrightarrow}\ \isavar{sS}\ {\isacharparenleft}{\kern0pt}\isaconst{trmVar}\ \isabound{i}{\isacharparenright}{\kern0pt}\ {\isacharbar}{\kern0pt}{\isasymin}{\isacharbar}{\kern0pt}\ \isavar{{\isasymGamma}}{\isacharsemicolon}{\kern0pt}\ \isaconst{gx{\isacharunderscore}{\kern0pt}set{\isachardot}{\kern0pt}gx{\isacharunderscore}{\kern0pt}XD}\ \isavar{sS}\ \isavar{W}\ \isavar{ent}\ \isavar{xops}\ \isavar{xar}\ \isavar{XA}\ \isavar{{\isasymGamma}\isactrlsub {\isadigit{0}}}{\isacharsemicolon}{\kern0pt}\ {\isasymAnd}\isabound{{\isasymphi}}{\isachardot}{\kern0pt}\ \isavar{ent}\ \isavar{{\isasymGamma}\isactrlsub {\isadigit{0}}}\ \isabound{{\isasymphi}}\ {\isasymLongrightarrow}\ \isavar{ent}\ \isavar{{\isasymGamma}}\ \isabound{{\isasymphi}}{\isasymrbrakk}\ {\isasymLongrightarrow}\ \isavar{ent}\ \isavar{{\isasymGamma}}\ {\isacharparenleft}{\kern0pt}\isaconst{gset{\isacharunderscore}{\kern0pt}ops{\isachardot}{\kern0pt}gz{\isacharunderscore}{\kern0pt}rep{\isacharunderscore}{\kern0pt}tau}\ \isavar{sEq}\ \isavar{sMem}\ \isavar{sAll}\ \isavar{{\isasympsi}}{\isacharparenright}{\kern0pt}}%
}%
\SNIP{Hybrids-Paper-Statements:context:gx-dec+1-0}{%
\isakeywordONE{context}\isamarkupfalse%
\ gx{\isacharunderscore}{\kern0pt}dec%
}%
\SNIP{Hybrids-Paper-Statements:thm:gx-dec-tr+1-0}{%
\isakeywordONE{thm}\isamarkupfalse%
\ gx{\isacharunderscore}{\kern0pt}dec{\isacharunderscore}{\kern0pt}tr%
\isanewline%
}%
\SNIP{Hybrids-Paper-Statements:thm:gx-dec-tr+1-1}{%
\isa{{\isasymlbrakk}\isaconst{gx{\isacharunderscore}{\kern0pt}dec}\ \isavar{sS}\ \isavar{sEq}\ \isavar{sMem}\ \isavar{sAll}\ \isavar{W}\ \isavar{HS}\ \isavar{ent}\ \isavar{sEmp}\ \isavar{xops}\ \isavar{xar}\ \isavar{XA}{\isacharsemicolon}{\kern0pt}\ \isaconst{zf{\isacharunderscore}{\kern0pt}syntax{\isachardot}{\kern0pt}zz{\isacharunderscore}{\kern0pt}xwf}\ {\isasymlbrace}\isaconst{roNot}{\isasymrbrace}\ {\isasymlbrace}\isaconst{roOr}{\isasymrbrace}\ {\isasymlbrace}\isaconst{roEq}{\isasymrbrace}\ {\isadigit{1}}{\isadigit{0}}\ {\isadigit{1}}{\isadigit{1}}\ \isavar{xops}\ \isavar{xar}\ \isavar{a}{\isacharsemicolon}{\kern0pt}\ \isaconst{wfcW}\ \isavar{W}\ \isavar{{\isasymDelta}}{\isacharsemicolon}{\kern0pt}\ \isaconst{gset{\isacharunderscore}{\kern0pt}sigW{\isachardot}{\kern0pt}gzTh}\ \isavar{sS}\ \isavar{X}\ {\isacharbar}{\kern0pt}{\isasymsubseteq}{\isacharbar}{\kern0pt}\ \isavar{{\isasymDelta}}{\isacharsemicolon}{\kern0pt}\ {\isasymAnd}\isabound{i}{\isachardot}{\kern0pt}\ \isaconst{free}\ \isabound{i}\ \isavar{a}\ {\isasymLongrightarrow}\ \isabound{i}\ {\isacharbar}{\kern0pt}{\isasymin}{\isacharbar}{\kern0pt}\ \isavar{X}{\isacharsemicolon}{\kern0pt}\ \isaconst{gx{\isacharunderscore}{\kern0pt}set{\isachardot}{\kern0pt}gx{\isacharunderscore}{\kern0pt}XD}\ \isavar{sS}\ \isavar{W}\ \isavar{ent}\ \isavar{xops}\ \isavar{xar}\ \isavar{XA}\ \isavar{{\isasymGamma}\isactrlsub {\isadigit{0}}}{\isacharsemicolon}{\kern0pt}\ {\isasymAnd}\isabound{{\isasympsi}}{\isachardot}{\kern0pt}\ \isavar{ent}\ \isavar{{\isasymGamma}\isactrlsub {\isadigit{0}}}\ \isabound{{\isasympsi}}\ {\isasymLongrightarrow}\ \isavar{ent}\ \isavar{{\isasymDelta}}\ \isabound{{\isasympsi}}{\isasymrbrakk}\ {\isasymLongrightarrow}\ \isavar{ent}\ \isavar{{\isasymDelta}}\ {\isacharparenleft}{\kern0pt}\isaconst{gset{\isacharunderscore}{\kern0pt}ops{\isachardot}{\kern0pt}gx{\isacharunderscore}{\kern0pt}tr}\ \isavar{sEq}\ \isavar{sMem}\ \isavar{sAll}\ \isavar{xops}\ \isavar{xar}\ \isavar{XA}\ \isavar{a}\ \isactrlbold B{\isacharparenright}{\kern0pt}}%
}%
\SNIP{Hybrids-Paper-Statements:thm:gz-decX+1-0}{%
\isakeywordONE{thm}\isamarkupfalse%
\ gz{\isacharunderscore}{\kern0pt}decX%
\isanewline%
}%
\SNIP{Hybrids-Paper-Statements:thm:gz-decX+1-1}{%
\isa{{\isasymlbrakk}\isaconst{gx{\isacharunderscore}{\kern0pt}dec}\ \isavar{sS}\ \isavar{sEq}\ \isavar{sMem}\ \isavar{sAll}\ \isavar{W}\ \isavar{HS}\ \isavar{ent}\ \isavar{sEmp}\ \isavar{xops}\ \isavar{xar}\ \isavar{XA}{\isacharsemicolon}{\kern0pt}\ \isaconst{gset{\isacharunderscore}{\kern0pt}ops{\isachardot}{\kern0pt}pure{\isacharunderscore}{\kern0pt}fmX}\ \isavar{sEq}\ \isavar{sMem}\ \isavar{sAll}\ \isavar{xops}\ \isavar{xar}\ \isavar{XA}\ \isavar{n}\ \isavar{{\isasymphi}}{\isacharsemicolon}{\kern0pt}\ \isaconst{wfcW}\ \isavar{W}\ \isavar{{\isasymDelta}}{\isacharsemicolon}{\kern0pt}\ \isaconst{gx{\isacharunderscore}{\kern0pt}set{\isachardot}{\kern0pt}gx{\isacharunderscore}{\kern0pt}XD}\ \isavar{sS}\ \isavar{W}\ \isavar{ent}\ \isavar{xops}\ \isavar{xar}\ \isavar{XA}\ \isavar{{\isasymGamma}\isactrlsub {\isadigit{0}}}{\isacharsemicolon}{\kern0pt}\ {\isasymAnd}\isabound{{\isasympsi}}{\isachardot}{\kern0pt}\ \isavar{ent}\ \isavar{{\isasymGamma}\isactrlsub {\isadigit{0}}}\ \isabound{{\isasympsi}}\ {\isasymLongrightarrow}\ \isavar{ent}\ \isavar{{\isasymDelta}}\ \isabound{{\isasympsi}}{\isacharsemicolon}{\kern0pt}\ {\isasymAnd}\isabound{i}{\isachardot}{\kern0pt}\ \isabound{i}\ {\isacharless}{\kern0pt}\ \isavar{n}\ {\isasymLongrightarrow}\ \isavar{ent}\ \isavar{{\isasymDelta}}\ {\isacharparenleft}{\kern0pt}\isavar{sS}\ {\isacharparenleft}{\kern0pt}\isavar{{\isasymsigma}}\ \isabound{i}{\isacharparenright}{\kern0pt}{\isacharparenright}{\kern0pt}{\isasymrbrakk}\ {\isasymLongrightarrow}\ \isavar{ent}\ \isavar{{\isasymDelta}}\ {\isacharparenleft}{\kern0pt}\isavar{{\isasymsigma}}\ {\isasymdownharpoonleft}\ \isavar{{\isasymphi}}\ \isactrlbold B{\isacharparenright}{\kern0pt}}%
}%
\SNIP{Hybrids-Paper-Statements:thm:gz-decX-ms+1-0}{%
\isakeywordONE{thm}\isamarkupfalse%
\ gz{\isacharunderscore}{\kern0pt}decX{\isacharunderscore}{\kern0pt}ms%
\isanewline%
}%
\SNIP{Hybrids-Paper-Statements:thm:gz-decX-ms+1-1}{%
\isa{{\isasymlbrakk}\isaconst{gx{\isacharunderscore}{\kern0pt}dec}\ \isavar{sS}\ \isavar{sEq}\ \isavar{sMem}\ \isavar{sAll}\ \isavar{W}\ \isavar{HS}\ \isavar{ent}\ \isavar{sEmp}\ \isavar{xops}\ \isavar{xar}\ \isavar{XA}{\isacharsemicolon}{\kern0pt}\ \isaconst{gset{\isacharunderscore}{\kern0pt}ops{\isachardot}{\kern0pt}pure{\isacharunderscore}{\kern0pt}fmX}\ \isavar{sEq}\ \isavar{sMem}\ \isavar{sAll}\ \isavar{xops}\ \isavar{xar}\ \isavar{XA}\ {\isacharparenleft}{\kern0pt}\isaconst{length}\ \isavar{ts}\ {\isacharplus}{\kern0pt}\ \isavar{k}{\isacharparenright}{\kern0pt}\ \isavar{{\isasymphi}}{\isacharsemicolon}{\kern0pt}\ \isaconst{wfcW}\ \isavar{W}\ \isavar{{\isasymDelta}}{\isacharsemicolon}{\kern0pt}\ \isaconst{gx{\isacharunderscore}{\kern0pt}set{\isachardot}{\kern0pt}gx{\isacharunderscore}{\kern0pt}XD}\ \isavar{sS}\ \isavar{W}\ \isavar{ent}\ \isavar{xops}\ \isavar{xar}\ \isavar{XA}\ \isavar{{\isasymGamma}\isactrlsub {\isadigit{0}}}{\isacharsemicolon}{\kern0pt}\ {\isasymAnd}\isabound{{\isasympsi}}{\isachardot}{\kern0pt}\ \isavar{ent}\ \isavar{{\isasymGamma}\isactrlsub {\isadigit{0}}}\ \isabound{{\isasympsi}}\ {\isasymLongrightarrow}\ \isavar{ent}\ \isavar{{\isasymDelta}}\ \isabound{{\isasympsi}}{\isacharsemicolon}{\kern0pt}\ {\isasymAnd}\isabound{t}{\isachardot}{\kern0pt}\ \isabound{t}\ {\isasymin}\ \isaconst{set}\ \isavar{ts}\ {\isasymLongrightarrow}\ \isavar{ent}\ \isavar{{\isasymDelta}}\ {\isacharparenleft}{\kern0pt}\isavar{sS}\ \isabound{t}{\isacharparenright}{\kern0pt}{\isacharsemicolon}{\kern0pt}\ {\isasymAnd}\isabound{i}{\isachardot}{\kern0pt}\ \isabound{i}\ {\isacharless}{\kern0pt}\ \isavar{k}\ {\isasymLongrightarrow}\ \isavar{ent}\ \isavar{{\isasymDelta}}\ {\isacharparenleft}{\kern0pt}\isavar{sS}\ {\isacharparenleft}{\kern0pt}\isaconst{trmVar}\ \isabound{i}{\isacharparenright}{\kern0pt}{\isacharparenright}{\kern0pt}{\isasymrbrakk}\ {\isasymLongrightarrow}\ \isavar{ent}\ \isavar{{\isasymDelta}}\ {\isacharparenleft}{\kern0pt}\isaconst{gzms}\ \isavar{ts}\ {\isasymdownharpoonleft}\ \isavar{{\isasymphi}}\ \isactrlbold B{\isacharparenright}{\kern0pt}}%
}%
\SNIP{Hybrids-Paper-Statements:context:gx-lang+1-0}{%
\isakeywordONE{context}\isamarkupfalse%
\ gx{\isacharunderscore}{\kern0pt}lang%
}%
\SNIP{Hybrids-Paper-Statements:thm:gx-tr-fset-subf+1-0}{%
\isakeywordONE{thm}\isamarkupfalse%
\ gx{\isacharunderscore}{\kern0pt}tr{\isacharunderscore}{\kern0pt}fset{\isacharunderscore}{\kern0pt}subf%
\isanewline%
}%
\SNIP{Hybrids-Paper-Statements:thm:gx-tr-fset-subf+1-1}{%
\isa{{\isasymlbrakk}\isaconst{gx{\isacharunderscore}{\kern0pt}lang}\ \isavar{sS}\ \isavar{sEq}\ \isavar{sMem}\ \isavar{sAll}\ \isavar{W}\ \isavar{HS}\ \isavar{xops}\ \isavar{xar}\ \isavar{XA}{\isacharsemicolon}{\kern0pt}\ {\isasymAnd}\isabound{{\isasympsi}}{\isachardot}{\kern0pt}\ \isabound{{\isasympsi}}\ {\isacharbar}{\kern0pt}{\isasymin}{\isacharbar}{\kern0pt}\ \isavar{{\isasymGamma}}\ {\isasymLongrightarrow}\ \isaconst{zf{\isacharunderscore}{\kern0pt}syntax{\isachardot}{\kern0pt}zz{\isacharunderscore}{\kern0pt}xwf}\ {\isasymlbrace}\isaconst{roNot}{\isasymrbrace}\ {\isasymlbrace}\isaconst{roOr}{\isasymrbrace}\ {\isasymlbrace}\isaconst{roEq}{\isasymrbrace}\ {\isadigit{1}}{\isadigit{0}}\ {\isadigit{1}}{\isadigit{1}}\ \isavar{xops}\ \isavar{xar}\ \isabound{{\isasympsi}}{\isacharsemicolon}{\kern0pt}\ {\isasymAnd}\isabound{i}{\isachardot}{\kern0pt}\ {\isasymexists}\isabound{q}{\isachardot}{\kern0pt}\ \isavar{{\isasymsigma}}\ \isabound{i}\ {\isacharequal}{\kern0pt}\ \isaconst{trmVar}\ \isabound{q}{\isasymrbrakk}\ {\isasymLongrightarrow}\ \isaconst{gset{\isacharunderscore}{\kern0pt}ops{\isachardot}{\kern0pt}gx{\isacharunderscore}{\kern0pt}tr}\ \isavar{sEq}\ \isavar{sMem}\ \isavar{sAll}\ \isavar{xops}\ \isavar{xar}\ \isavar{XA}\ {\isacharbar}{\kern0pt}{\isacharbackquote}{\kern0pt}{\isacharbar}{\kern0pt}\ {\isacharparenleft}{\kern0pt}{\isasymdownharpoonleft}{\isacharparenright}{\kern0pt}\ \isavar{{\isasymsigma}}\ {\isacharbar}{\kern0pt}{\isacharbackquote}{\kern0pt}{\isacharbar}{\kern0pt}\ \isavar{{\isasymGamma}}\ {\isacharequal}{\kern0pt}\ {\isacharparenleft}{\kern0pt}{\isasymdownharpoonleft}{\isacharparenright}{\kern0pt}\ \isavar{{\isasymsigma}}\ {\isacharbar}{\kern0pt}{\isacharbackquote}{\kern0pt}{\isacharbar}{\kern0pt}\ \isaconst{gset{\isacharunderscore}{\kern0pt}ops{\isachardot}{\kern0pt}gx{\isacharunderscore}{\kern0pt}tr}\ \isavar{sEq}\ \isavar{sMem}\ \isavar{sAll}\ \isavar{xops}\ \isavar{xar}\ \isavar{XA}\ {\isacharbar}{\kern0pt}{\isacharbackquote}{\kern0pt}{\isacharbar}{\kern0pt}\ \isavar{{\isasymGamma}}}%
}%
\SNIP{Hybrids-Paper-Statements:thm:pure-fmX-gzsw+1-0}{%
\isakeywordONE{thm}\isamarkupfalse%
\ pure{\isacharunderscore}{\kern0pt}fmX{\isacharunderscore}{\kern0pt}gzsw%
\isanewline%
}%
\SNIP{Hybrids-Paper-Statements:thm:pure-fmX-gzsw+1-1}{%
\isa{{\isasymlbrakk}\isaconst{gx{\isacharunderscore}{\kern0pt}lang}\ \isavar{sS}\ \isavar{sEq}\ \isavar{sMem}\ \isavar{sAll}\ \isavar{W}\ \isavar{HS}\ \isavar{xops}\ \isavar{xar}\ \isavar{XA}{\isacharsemicolon}{\kern0pt}\ \isaconst{gset{\isacharunderscore}{\kern0pt}ops{\isachardot}{\kern0pt}pure{\isacharunderscore}{\kern0pt}fmX}\ \isavar{sEq}\ \isavar{sMem}\ \isavar{sAll}\ \isavar{xops}\ \isavar{xar}\ \isavar{XA}\ {\isacharparenleft}{\kern0pt}\isaconst{Suc}\ {\isacharparenleft}{\kern0pt}\isaconst{Suc}\ \isavar{k}{\isacharparenright}{\kern0pt}{\isacharparenright}{\kern0pt}\ \isavar{{\isasymphi}}{\isasymrbrakk}\ {\isasymLongrightarrow}\ \isaconst{gset{\isacharunderscore}{\kern0pt}ops{\isachardot}{\kern0pt}pure{\isacharunderscore}{\kern0pt}fmX}\ \isavar{sEq}\ \isavar{sMem}\ \isavar{sAll}\ \isavar{xops}\ \isavar{xar}\ \isavar{XA}\ {\isacharparenleft}{\kern0pt}\isaconst{Suc}\ {\isacharparenleft}{\kern0pt}\isaconst{Suc}\ \isavar{k}{\isacharparenright}{\kern0pt}{\isacharparenright}{\kern0pt}\ {\isacharparenleft}{\kern0pt}\isaconst{gzsw}\ {\isasymdownharpoonleft}\ \isavar{{\isasymphi}}{\isacharparenright}{\kern0pt}}%
}%
\SNIP{Hybrids-Paper-Statements:thm:pure-fmX-gzth+1-0}{%
\isakeywordONE{thm}\isamarkupfalse%
\ pure{\isacharunderscore}{\kern0pt}fmX{\isacharunderscore}{\kern0pt}gzth%
\isanewline%
}%
\SNIP{Hybrids-Paper-Statements:thm:pure-fmX-gzth+1-1}{%
\isa{{\isasymlbrakk}\isaconst{gx{\isacharunderscore}{\kern0pt}lang}\ \isavar{sS}\ \isavar{sEq}\ \isavar{sMem}\ \isavar{sAll}\ \isavar{W}\ \isavar{HS}\ \isavar{xops}\ \isavar{xar}\ \isavar{XA}{\isacharsemicolon}{\kern0pt}\ \isaconst{gset{\isacharunderscore}{\kern0pt}ops{\isachardot}{\kern0pt}pure{\isacharunderscore}{\kern0pt}fmX}\ \isavar{sEq}\ \isavar{sMem}\ \isavar{sAll}\ \isavar{xops}\ \isavar{xar}\ \isavar{XA}\ {\isacharparenleft}{\kern0pt}\isaconst{Suc}\ {\isacharparenleft}{\kern0pt}\isaconst{Suc}\ \isavar{k}{\isacharparenright}{\kern0pt}{\isacharparenright}{\kern0pt}\ \isavar{{\isasymphi}}{\isacharsemicolon}{\kern0pt}\ \isavar{dx}\ {\isacharless}{\kern0pt}\ \isavar{k}\ {\isacharplus}{\kern0pt}\ {\isadigit{4}}{\isacharsemicolon}{\kern0pt}\ \isavar{dy}\ {\isacharless}{\kern0pt}\ \isavar{k}\ {\isacharplus}{\kern0pt}\ {\isadigit{4}}{\isasymrbrakk}\ {\isasymLongrightarrow}\ \isaconst{gset{\isacharunderscore}{\kern0pt}ops{\isachardot}{\kern0pt}pure{\isacharunderscore}{\kern0pt}fmX}\ \isavar{sEq}\ \isavar{sMem}\ \isavar{sAll}\ \isavar{xops}\ \isavar{xar}\ \isavar{XA}\ {\isacharparenleft}{\kern0pt}\isavar{k}\ {\isacharplus}{\kern0pt}\ {\isadigit{4}}{\isacharparenright}{\kern0pt}\ {\isacharparenleft}{\kern0pt}\isaconst{gzth}\ \isavar{dx}\ \isavar{dy}\ {\isasymdownharpoonleft}\ \isavar{{\isasymphi}}{\isacharparenright}{\kern0pt}}%
}%
\SNIP{Hybrids-Paper-Statements:context:gsetW-empty+1-0}{%
\isakeywordONE{context}\isamarkupfalse%
\ gsetW{\isacharunderscore}{\kern0pt}empty%
}%
\SNIP{Hybrids-Paper-Statements:thm:gz-J-ax+1-0}{%
\isakeywordONE{thm}\isamarkupfalse%
\ gz{\isacharunderscore}{\kern0pt}J{\isacharunderscore}{\kern0pt}ax%
\isanewline%
}%
\SNIP{Hybrids-Paper-Statements:thm:gz-J-ax+1-1}{%
\isa{{\isasymlbrakk}\isaconst{gsetW{\isacharunderscore}{\kern0pt}empty}\ \isavar{sS}\ \isavar{sEq}\ \isavar{sMem}\ \isavar{sAll}\ \isavar{W}\ \isavar{HS}\ \isavar{ent}\ \isavar{sEmp}{\isacharsemicolon}{\kern0pt}\ {\isasymAnd}\isabound{{\isasymDelta}}{\isachardot}{\kern0pt}\ {\isasymlbrakk}\isaconst{wfcW}\ \isavar{W}\ \isabound{{\isasymDelta}}{\isacharsemicolon}{\kern0pt}\ {\isasymAnd}\isabound{i}{\isachardot}{\kern0pt}\ \isabound{i}\ {\isacharless}{\kern0pt}\ \isavar{K}\ {\isasymLongrightarrow}\ \isavar{sS}\ {\isacharparenleft}{\kern0pt}\isaconst{trmVar}\ \isabound{i}{\isacharparenright}{\kern0pt}\ {\isacharbar}{\kern0pt}{\isasymin}{\isacharbar}{\kern0pt}\ \isabound{{\isasymDelta}}{\isasymrbrakk}\ {\isasymLongrightarrow}\ \isavar{ent}\ \isabound{{\isasymDelta}}\ {\isacharparenleft}{\kern0pt}\isaconst{gset{\isacharunderscore}{\kern0pt}ops{\isachardot}{\kern0pt}gz{\isacharunderscore}{\kern0pt}tr}\ \isavar{sEq}\ \isavar{sMem}\ \isavar{sAll}\ \isavar{c}{\isacharparenright}{\kern0pt}{\isasymrbrakk}\ {\isasymLongrightarrow}\ \isaconst{gsetW{\isachardot}{\kern0pt}gz{\isacharunderscore}{\kern0pt}J}\ \isavar{sS}\ \isavar{sEq}\ \isavar{sMem}\ \isavar{sAll}\ \isavar{ent}\ \isavar{{\isasymGamma}}\ \isavar{c}}%
}%
\SNIP{Hybrids-Paper-Statements:thm:gz-J-closed+1-0}{%
\isakeywordONE{thm}\isamarkupfalse%
\ gz{\isacharunderscore}{\kern0pt}J{\isacharunderscore}{\kern0pt}closed%
\isanewline%
}%
\SNIP{Hybrids-Paper-Statements:thm:gz-J-closed+1-1}{%
\isa{{\isasymlbrakk}\isaconst{gsetW{\isacharunderscore}{\kern0pt}empty}\ \isavar{sS}\ \isavar{sEq}\ \isavar{sMem}\ \isavar{sAll}\ \isavar{W}\ \isavar{HS}\ \isavar{ent}\ \isavar{sEmp}{\isacharsemicolon}{\kern0pt}\ \isaconst{gsetW{\isachardot}{\kern0pt}gz{\isacharunderscore}{\kern0pt}J}\ \isavar{sS}\ \isavar{sEq}\ \isavar{sMem}\ \isavar{sAll}\ \isavar{ent}\ {\isacharbraceleft}{\kern0pt}{\isacharbar}{\kern0pt}{\isacharbar}{\kern0pt}{\isacharbraceright}{\kern0pt}\ \isavar{c}{\isacharsemicolon}{\kern0pt}\ {\isasymAnd}\isabound{i}{\isachardot}{\kern0pt}\ {\isasymnot}\ \isaconst{free}\ \isabound{i}\ \isavar{c}{\isasymrbrakk}\ {\isasymLongrightarrow}\ \isavar{ent}\ {\isacharbraceleft}{\kern0pt}{\isacharbar}{\kern0pt}{\isacharbar}{\kern0pt}{\isacharbraceright}{\kern0pt}\ {\isacharparenleft}{\kern0pt}\isaconst{gset{\isacharunderscore}{\kern0pt}ops{\isachardot}{\kern0pt}gz{\isacharunderscore}{\kern0pt}tr}\ \isavar{sEq}\ \isavar{sMem}\ \isavar{sAll}\ \isavar{c}{\isacharparenright}{\kern0pt}}%
}%
\SNIP{Hybrids-Paper-Statements:thm:gz-J-contra+1-0}{%
\isakeywordONE{thm}\isamarkupfalse%
\ gz{\isacharunderscore}{\kern0pt}J{\isacharunderscore}{\kern0pt}contra%
\isanewline%
}%
\SNIP{Hybrids-Paper-Statements:thm:gz-J-contra+1-1}{%
\isa{{\isasymlbrakk}\isaconst{gsetW{\isacharunderscore}{\kern0pt}empty}\ \isavar{sS}\ \isavar{sEq}\ \isavar{sMem}\ \isavar{sAll}\ \isavar{W}\ \isavar{HS}\ \isavar{ent}\ \isavar{sEmp}{\isacharsemicolon}{\kern0pt}\ \isaconst{gsetW{\isachardot}{\kern0pt}gz{\isacharunderscore}{\kern0pt}J}\ \isavar{sS}\ \isavar{sEq}\ \isavar{sMem}\ \isavar{sAll}\ \isavar{ent}\ {\isacharbraceleft}{\kern0pt}{\isacharbar}{\kern0pt}{\isacharbar}{\kern0pt}{\isacharbraceright}{\kern0pt}\ {\isacharparenleft}{\kern0pt}\isactrlbold {\isasymnot}\isactrlbold v\isactrlsub {\isadigit{0}}\ \isactrlbold {\isacharequal}{\kern0pt}\ \isactrlbold v\isactrlsub {\isadigit{0}}{\isacharparenright}{\kern0pt}{\isacharsemicolon}{\kern0pt}\ \isavar{W}\ \isavar{c}{\isacharsemicolon}{\kern0pt}\ {\isasymAnd}\isabound{i}{\isachardot}{\kern0pt}\ {\isasymnot}\ \isaconst{free}\ \isabound{i}\ \isavar{c}{\isasymrbrakk}\ {\isasymLongrightarrow}\ \isavar{ent}\ {\isacharbraceleft}{\kern0pt}{\isacharbar}{\kern0pt}{\isacharbar}{\kern0pt}{\isacharbraceright}{\kern0pt}\ \isavar{c}}%
}%
\SNIP{Hybrids-Paper-Statements:thm:gz-strengthen-to+1-0}{%
\isakeywordONE{thm}\isamarkupfalse%
\ gz{\isacharunderscore}{\kern0pt}strengthen{\isacharunderscore}{\kern0pt}to%
\isanewline%
}%
\SNIP{Hybrids-Paper-Statements:thm:gz-strengthen-to+1-1}{%
\isa{{\isasymlbrakk}\isaconst{gsetW{\isacharunderscore}{\kern0pt}empty}\ \isavar{sS}\ \isavar{sEq}\ \isavar{sMem}\ \isavar{sAll}\ \isavar{W}\ \isavar{HS}\ \isavar{ent}\ \isavar{sEmp}{\isacharsemicolon}{\kern0pt}\ \isavar{ent}\ {\isacharparenleft}{\kern0pt}\isaconst{gset{\isacharunderscore}{\kern0pt}sigW{\isachardot}{\kern0pt}gzTh}\ \isavar{sS}\ \isavar{X{\isacharprime}{\kern0pt}}\ {\isacharbar}{\kern0pt}{\isasymunion}{\isacharbar}{\kern0pt}\ \isavar{{\isasymDelta}}{\isacharparenright}{\kern0pt}\ \isavar{c}{\isacharsemicolon}{\kern0pt}\ \isaconst{wfcW}\ \isavar{W}\ \isavar{{\isasymDelta}}{\isacharsemicolon}{\kern0pt}\ {\isasymAnd}\isabound{j}{\isachardot}{\kern0pt}\ {\isasymlbrakk}\isabound{j}\ {\isacharbar}{\kern0pt}{\isasymin}{\isacharbar}{\kern0pt}\ \isavar{X{\isacharprime}{\kern0pt}}{\isacharsemicolon}{\kern0pt}\ \isabound{j}\ {\isacharbar}{\kern0pt}{\isasymnotin}{\isacharbar}{\kern0pt}\ \isavar{X}{\isasymrbrakk}\ {\isasymLongrightarrow}\ {\isasymnot}\ \isaconst{free}\ \isabound{j}\ \isavar{{\isasymDelta}}\ {\isasymand}\ {\isasymnot}\ \isaconst{free}\ \isabound{j}\ \isavar{c}{\isasymrbrakk}\ {\isasymLongrightarrow}\ \isavar{ent}\ {\isacharparenleft}{\kern0pt}\isaconst{gset{\isacharunderscore}{\kern0pt}sigW{\isachardot}{\kern0pt}gzTh}\ \isavar{sS}\ \isavar{X}\ {\isacharbar}{\kern0pt}{\isasymunion}{\isacharbar}{\kern0pt}\ \isavar{{\isasymDelta}}{\isacharparenright}{\kern0pt}\ \isavar{c}}%
}%
\SNIP{Hybrids-Paper-Statements:thm:gz-zder-embed+1-0}{%
\isakeywordONE{thm}\isamarkupfalse%
\ gz{\isacharunderscore}{\kern0pt}zder{\isacharunderscore}{\kern0pt}embed%
\isanewline%
}%
\SNIP{Hybrids-Paper-Statements:thm:gz-zder-embed+1-1}{%
\isa{{\isasymlbrakk}\isaconst{gsetW{\isacharunderscore}{\kern0pt}empty}\ \isavar{sS}\ \isavar{sEq}\ \isavar{sMem}\ \isavar{sAll}\ \isavar{W}\ \isavar{HS}\ \isavar{ent}\ \isavar{sEmp}{\isacharsemicolon}{\kern0pt}\ {\isasymAnd}\isabound{a}\ \isabound{{\isasymDelta}}\ \isabound{X}{\isachardot}{\kern0pt}\ {\isasymlbrakk}\isavar{Dn}\ \isabound{a}{\isacharsemicolon}{\kern0pt}\ \isaconst{zf{\isacharunderscore}{\kern0pt}syntax{\isachardot}{\kern0pt}zz{\isacharunderscore}{\kern0pt}zwf}\ {\isasymlbrace}\isaconst{roNot}{\isasymrbrace}\ {\isasymlbrace}\isaconst{roOr}{\isasymrbrace}\ {\isasymlbrace}\isaconst{roEq}{\isasymrbrace}\ {\isadigit{1}}{\isadigit{0}}\ {\isadigit{1}}{\isadigit{1}}\ \isabound{a}{\isacharsemicolon}{\kern0pt}\ \isaconst{wfcW}\ \isavar{W}\ \isabound{{\isasymDelta}}{\isacharsemicolon}{\kern0pt}\ \isaconst{gset{\isacharunderscore}{\kern0pt}sigW{\isachardot}{\kern0pt}gzTh}\ \isavar{sS}\ \isabound{X}\ {\isacharbar}{\kern0pt}{\isasymsubseteq}{\isacharbar}{\kern0pt}\ \isabound{{\isasymDelta}}{\isacharsemicolon}{\kern0pt}\ {\isasymAnd}\isabound{i}{\isachardot}{\kern0pt}\ \isaconst{free}\ \isabound{i}\ \isabound{a}\ {\isasymLongrightarrow}\ \isabound{i}\ {\isacharbar}{\kern0pt}{\isasymin}{\isacharbar}{\kern0pt}\ \isabound{X}{\isasymrbrakk}\ {\isasymLongrightarrow}\ \isavar{ent}\ \isabound{{\isasymDelta}}\ {\isacharparenleft}{\kern0pt}\isaconst{gset{\isacharunderscore}{\kern0pt}ops{\isachardot}{\kern0pt}gz{\isacharunderscore}{\kern0pt}tr}\ \isavar{sEq}\ \isavar{sMem}\ \isavar{sAll}\ \isabound{a}\ \isactrlbold B{\isacharparenright}{\kern0pt}{\isacharsemicolon}{\kern0pt}\ {\isasymAnd}\isabound{c{\isacharprime}{\kern0pt}}\ \isabound{{\isasymGamma}{\isacharprime}{\kern0pt}}{\isachardot}{\kern0pt}\ {\isasymlbrakk}\isaconst{zf{\isacharunderscore}{\kern0pt}syntax{\isachardot}{\kern0pt}zf{\isacharunderscore}{\kern0pt}axiom}\ {\isasymlbrace}\isaconst{roNot}{\isasymrbrace}\ {\isasymlbrace}\isaconst{roOr}{\isasymrbrace}\ {\isasymlbrace}\isaconst{roEq}{\isasymrbrace}\ {\isadigit{1}}{\isadigit{0}}\ {\isadigit{1}}{\isadigit{1}}\ \isavar{wac}\ \isabound{c{\isacharprime}{\kern0pt}}{\isacharsemicolon}{\kern0pt}\ \isavar{Ax}\ \isabound{c{\isacharprime}{\kern0pt}}{\isacharsemicolon}{\kern0pt}\ \isaconst{zf{\isacharunderscore}{\kern0pt}syntax{\isachardot}{\kern0pt}zz{\isacharunderscore}{\kern0pt}zwf}\ {\isasymlbrace}\isaconst{roNot}{\isasymrbrace}\ {\isasymlbrace}\isaconst{roOr}{\isasymrbrace}\ {\isasymlbrace}\isaconst{roEq}{\isasymrbrace}\ {\isadigit{1}}{\isadigit{0}}\ {\isadigit{1}}{\isadigit{1}}\ \isabound{c{\isacharprime}{\kern0pt}}{\isasymrbrakk}\ {\isasymLongrightarrow}\ \isaconst{gsetW{\isachardot}{\kern0pt}gz{\isacharunderscore}{\kern0pt}J}\ \isavar{sS}\ \isavar{sEq}\ \isavar{sMem}\ \isavar{sAll}\ \isavar{ent}\ \isabound{{\isasymGamma}{\isacharprime}{\kern0pt}}\ \isabound{c{\isacharprime}{\kern0pt}}{\isacharsemicolon}{\kern0pt}\ \isaconst{prf{\isacharunderscore}{\kern0pt}derives{\isachardot}{\kern0pt}valid}\ {\isacharparenleft}{\kern0pt}\isaconst{gz{\isacharunderscore}{\kern0pt}zder}\ \isavar{Dn}\ \isavar{Ax}\ \isavar{wac}{\isacharparenright}{\kern0pt}\ \isavar{P}{\isacharsemicolon}{\kern0pt}\ \isaconst{zf{\isacharunderscore}{\kern0pt}syntax{\isachardot}{\kern0pt}zz{\isacharunderscore}{\kern0pt}zwf{\isacharunderscore}{\kern0pt}prf}\ {\isasymlbrace}\isaconst{roNot}{\isasymrbrace}\ {\isasymlbrace}\isaconst{roOr}{\isasymrbrace}\ {\isasymlbrace}\isaconst{roEq}{\isasymrbrace}\ {\isadigit{1}}{\isadigit{0}}\ {\isadigit{1}}{\isadigit{1}}\ \isavar{P}{\isacharsemicolon}{\kern0pt}\ \isavar{P}\ {\isasymC}{\isasymlbrakk}\isavar{{\isasymGamma}}\ {\isasymturnstile}\ \isavar{c}{\isasymrbrakk}{\isasymrbrakk}\ {\isasymLongrightarrow}\ \isaconst{gsetW{\isachardot}{\kern0pt}gz{\isacharunderscore}{\kern0pt}J}\ \isavar{sS}\ \isavar{sEq}\ \isavar{sMem}\ \isavar{sAll}\ \isavar{ent}\ \isavar{{\isasymGamma}}\ \isavar{c}}%
}%
\SNIP{Hybrids-Paper-Statements:thm:gs-emp-S+2-0}{%
\isakeywordONE{thm}\isamarkupfalse%
\ gs{\isacharunderscore}{\kern0pt}emp{\isacharunderscore}{\kern0pt}S%
\isanewline%
}%
\SNIP{Hybrids-Paper-Statements:thm:gs-emp-S+2-1}{%
\isa{\isaconst{gsetW{\isacharunderscore}{\kern0pt}empty}\ \isavar{sS}\ \isavar{sEq}\ \isavar{sMem}\ \isavar{sAll}\ \isavar{W}\ \isavar{HS}\ \isavar{ent}\ \isavar{sEmp}\ {\isasymLongrightarrow}\ \isavar{ent}\ \isavar{{\isasymGamma}}\ {\isacharparenleft}{\kern0pt}\isavar{sS}\ \isavar{sEmp}{\isacharparenright}{\kern0pt}}%
}%
\SNIP{Hybrids-Paper-Statements:thm:gs-emp-nmem+2-0}{%
\isakeywordONE{thm}\isamarkupfalse%
\ gs{\isacharunderscore}{\kern0pt}emp{\isacharunderscore}{\kern0pt}nmem%
\isanewline%
}%
\SNIP{Hybrids-Paper-Statements:thm:gs-emp-nmem+2-1}{%
\isa{{\isasymlbrakk}\isaconst{gsetW{\isacharunderscore}{\kern0pt}empty}\ \isavar{sS}\ \isavar{sEq}\ \isavar{sMem}\ \isavar{sAll}\ \isavar{W}\ \isavar{HS}\ \isavar{ent}\ \isavar{sEmp}{\isacharsemicolon}{\kern0pt}\ \isavar{ent}\ \isavar{{\isasymGamma}}\ {\isacharparenleft}{\kern0pt}\isavar{sS}\ \isavar{x}{\isacharparenright}{\kern0pt}{\isasymrbrakk}\ {\isasymLongrightarrow}\ \isavar{ent}\ \isavar{{\isasymGamma}}\ {\isacharparenleft}{\kern0pt}\isactrlbold {\isasymnot}\isavar{sMem}\ \isavar{x}\ \isavar{sEmp}{\isacharparenright}{\kern0pt}}%
}%
\SNIP{Hybrids-Paper-Statements:thm:gz-strengthen+2-0}{%
\isakeywordONE{thm}\isamarkupfalse%
\ gz{\isacharunderscore}{\kern0pt}strengthen%
\isanewline%
}%
\SNIP{Hybrids-Paper-Statements:thm:gz-strengthen+2-1}{%
\isa{{\isasymlbrakk}\isaconst{gsetW{\isacharunderscore}{\kern0pt}empty}\ \isavar{sS}\ \isavar{sEq}\ \isavar{sMem}\ \isavar{sAll}\ \isavar{W}\ \isavar{HS}\ \isavar{ent}\ \isavar{sEmp}{\isacharsemicolon}{\kern0pt}\ \isavar{ent}\ {\isacharparenleft}{\kern0pt}\isavar{sS}\ {\isacharparenleft}{\kern0pt}\isaconst{trmVar}\ \isavar{j}{\isacharparenright}{\kern0pt}\ {\isasymtriangleright}\ \isavar{{\isasymDelta}}{\isacharparenright}{\kern0pt}\ \isavar{c}{\isacharsemicolon}{\kern0pt}\ {\isasymnot}\ \isaconst{free}\ \isavar{j}\ \isavar{{\isasymDelta}}{\isacharsemicolon}{\kern0pt}\ {\isasymnot}\ \isaconst{free}\ \isavar{j}\ \isavar{c}{\isacharsemicolon}{\kern0pt}\ \isaconst{wfcW}\ \isavar{W}\ {\isacharparenleft}{\kern0pt}\isavar{sS}\ {\isacharparenleft}{\kern0pt}\isaconst{trmVar}\ \isavar{j}{\isacharparenright}{\kern0pt}\ {\isasymtriangleright}\ \isavar{{\isasymDelta}}{\isacharparenright}{\kern0pt}{\isasymrbrakk}\ {\isasymLongrightarrow}\ \isavar{ent}\ \isavar{{\isasymDelta}}\ \isavar{c}}%
}%
\SNIP{Hybrids-Paper-Statements:context:gzaW-acS+1-0}{%
\isakeywordONE{context}\isamarkupfalse%
\ gzaW{\isacharunderscore}{\kern0pt}acS%
}%
\SNIP{Hybrids-Paper-Statements:thm:gz-ac-inst+1-0}{%
\isakeywordONE{thm}\isamarkupfalse%
\ gz{\isacharunderscore}{\kern0pt}ac{\isacharunderscore}{\kern0pt}inst%
\isanewline%
}%
\SNIP{Hybrids-Paper-Statements:thm:gz-ac-inst+1-1}{%
\isa{{\isasymlbrakk}\isaconst{gzaW{\isacharunderscore}{\kern0pt}acS}\ \isavar{sS}\ \isavar{sEq}\ \isavar{sMem}\ \isavar{sAll}\ \isavar{W}\ \isavar{HS}\ \isavar{ent}\ \isavar{sEmp}\ \isavar{sRep}\ \isavar{sCh}{\isacharsemicolon}{\kern0pt}\ \isaconst{wfcW}\ \isavar{W}\ \isavar{{\isasymDelta}}{\isasymrbrakk}\ {\isasymLongrightarrow}\ \isavar{ent}\ \isavar{{\isasymDelta}}\ {\isacharparenleft}{\kern0pt}\isaconst{gset{\isacharunderscore}{\kern0pt}ops{\isachardot}{\kern0pt}gz{\isacharunderscore}{\kern0pt}ac{\isacharunderscore}{\kern0pt}tau}\ \isavar{sEq}\ \isavar{sMem}\ \isavar{sAll}{\isacharparenright}{\kern0pt}}%
}%
\SNIP{Hybrids-Paper-Statements:thm:gz-ax-ac+1-0}{%
\isakeywordONE{thm}\isamarkupfalse%
\ gz{\isacharunderscore}{\kern0pt}ax{\isacharunderscore}{\kern0pt}ac%
\isanewline%
}%
\SNIP{Hybrids-Paper-Statements:thm:gz-ax-ac+1-1}{%
\isa{\isaconst{gzaW{\isacharunderscore}{\kern0pt}acS}\ \isavar{sS}\ \isavar{sEq}\ \isavar{sMem}\ \isavar{sAll}\ \isavar{W}\ \isavar{HS}\ \isavar{ent}\ \isavar{sEmp}\ \isavar{sRep}\ \isavar{sCh}\ {\isasymLongrightarrow}\ \isaconst{gsetW{\isachardot}{\kern0pt}gz{\isacharunderscore}{\kern0pt}J}\ \isavar{sS}\ \isavar{sEq}\ \isavar{sMem}\ \isavar{sAll}\ \isavar{ent}\ \isavar{{\isasymGamma}}\ {\isacharparenleft}{\kern0pt}\isaconst{zf{\isacharunderscore}{\kern0pt}syntax{\isachardot}{\kern0pt}zf{\isacharunderscore}{\kern0pt}ac}\ {\isasymlbrace}\isaconst{roNot}{\isasymrbrace}\ {\isasymlbrace}\isaconst{roOr}{\isasymrbrace}\ {\isasymlbrace}\isaconst{roEq}{\isasymrbrace}\ {\isadigit{1}}{\isadigit{0}}\ {\isadigit{1}}{\isadigit{1}}{\isacharparenright}{\kern0pt}}%
}%
\SNIP{Hybrids-Paper-Statements:context:gzaW-ext+1-0}{%
\isakeywordONE{context}\isamarkupfalse%
\ gzaW{\isacharunderscore}{\kern0pt}ext%
}%
\SNIP{Hybrids-Paper-Statements:thm:gz-ax-ext+1-0}{%
\isakeywordONE{thm}\isamarkupfalse%
\ gz{\isacharunderscore}{\kern0pt}ax{\isacharunderscore}{\kern0pt}ext%
\isanewline%
}%
\SNIP{Hybrids-Paper-Statements:thm:gz-ax-ext+1-1}{%
\isa{\isaconst{gzaW{\isacharunderscore}{\kern0pt}ext}\ \isavar{sS}\ \isavar{sEq}\ \isavar{sMem}\ \isavar{sAll}\ \isavar{W}\ \isavar{HS}\ \isavar{ent}\ \isavar{sEmp}\ {\isasymLongrightarrow}\ \isaconst{gsetW{\isachardot}{\kern0pt}gz{\isacharunderscore}{\kern0pt}J}\ \isavar{sS}\ \isavar{sEq}\ \isavar{sMem}\ \isavar{sAll}\ \isavar{ent}\ \isavar{{\isasymGamma}}\ {\isacharparenleft}{\kern0pt}\isaconst{zf{\isacharunderscore}{\kern0pt}syntax{\isachardot}{\kern0pt}zf{\isacharunderscore}{\kern0pt}ext}\ {\isasymlbrace}\isaconst{roNot}{\isasymrbrace}\ {\isasymlbrace}\isaconst{roOr}{\isasymrbrace}\ {\isasymlbrace}\isaconst{roEq}{\isasymrbrace}\ {\isadigit{1}}{\isadigit{0}}\ {\isadigit{1}}{\isadigit{1}}{\isacharparenright}{\kern0pt}}%
}%
\SNIP{Hybrids-Paper-Statements:context:gzaW-foundS+1-0}{%
\isakeywordONE{context}\isamarkupfalse%
\ gzaW{\isacharunderscore}{\kern0pt}foundS%
}%
\SNIP{Hybrids-Paper-Statements:thm:gz-ax-found+1-0}{%
\isakeywordONE{thm}\isamarkupfalse%
\ gz{\isacharunderscore}{\kern0pt}ax{\isacharunderscore}{\kern0pt}found%
\isanewline%
}%
\SNIP{Hybrids-Paper-Statements:thm:gz-ax-found+1-1}{%
\isa{\isaconst{gzaW{\isacharunderscore}{\kern0pt}foundS}\ \isavar{sS}\ \isavar{sEq}\ \isavar{sMem}\ \isavar{sAll}\ \isavar{W}\ \isavar{HS}\ \isavar{ent}\ \isavar{sEmp}\ {\isasymLongrightarrow}\ \isaconst{gsetW{\isachardot}{\kern0pt}gz{\isacharunderscore}{\kern0pt}J}\ \isavar{sS}\ \isavar{sEq}\ \isavar{sMem}\ \isavar{sAll}\ \isavar{ent}\ \isavar{{\isasymGamma}}\ {\isacharparenleft}{\kern0pt}\isaconst{zf{\isacharunderscore}{\kern0pt}syntax{\isachardot}{\kern0pt}zf{\isacharunderscore}{\kern0pt}found}\ {\isasymlbrace}\isaconst{roNot}{\isasymrbrace}\ {\isasymlbrace}\isaconst{roOr}{\isasymrbrace}\ {\isadigit{1}}{\isadigit{0}}\ {\isadigit{1}}{\isadigit{1}}{\isacharparenright}{\kern0pt}}%
}%
\SNIP{Hybrids-Paper-Statements:thm:gz-found-inst+1-0}{%
\isakeywordONE{thm}\isamarkupfalse%
\ gz{\isacharunderscore}{\kern0pt}found{\isacharunderscore}{\kern0pt}inst%
\isanewline%
}%
\SNIP{Hybrids-Paper-Statements:thm:gz-found-inst+1-1}{%
\isa{{\isasymlbrakk}\isaconst{gzaW{\isacharunderscore}{\kern0pt}foundS}\ \isavar{sS}\ \isavar{sEq}\ \isavar{sMem}\ \isavar{sAll}\ \isavar{W}\ \isavar{HS}\ \isavar{ent}\ \isavar{sEmp}{\isacharsemicolon}{\kern0pt}\ \isaconst{wfcW}\ \isavar{W}\ \isavar{{\isasymDelta}}{\isasymrbrakk}\ {\isasymLongrightarrow}\ \isavar{ent}\ \isavar{{\isasymDelta}}\ {\isacharparenleft}{\kern0pt}\isaconst{gset{\isacharunderscore}{\kern0pt}ops{\isachardot}{\kern0pt}gz{\isacharunderscore}{\kern0pt}tr}\ \isavar{sEq}\ \isavar{sMem}\ \isavar{sAll}\ {\isacharparenleft}{\kern0pt}\isaconst{zf{\isacharunderscore}{\kern0pt}syntax{\isachardot}{\kern0pt}zf{\isacharunderscore}{\kern0pt}found}\ {\isasymlbrace}\isaconst{roNot}{\isasymrbrace}\ {\isasymlbrace}\isaconst{roOr}{\isasymrbrace}\ {\isadigit{1}}{\isadigit{0}}\ {\isadigit{1}}{\isadigit{1}}{\isacharparenright}{\kern0pt}{\isacharparenright}{\kern0pt}}%
}%
\SNIP{Hybrids-Paper-Statements:context:gzaW-inf+1-0}{%
\isakeywordONE{context}\isamarkupfalse%
\ gzaW{\isacharunderscore}{\kern0pt}inf%
}%
\SNIP{Hybrids-Paper-Statements:thm:gz-ax-inf+1-0}{%
\isakeywordONE{thm}\isamarkupfalse%
\ gz{\isacharunderscore}{\kern0pt}ax{\isacharunderscore}{\kern0pt}inf%
\isanewline%
}%
\SNIP{Hybrids-Paper-Statements:thm:gz-ax-inf+1-1}{%
\isa{\isaconst{gzaW{\isacharunderscore}{\kern0pt}inf}\ \isavar{sS}\ \isavar{sEq}\ \isavar{sMem}\ \isavar{sAll}\ \isavar{W}\ \isavar{HS}\ \isavar{ent}\ \isavar{sEmp}\ \isavar{sPair}\ \isavar{sUni}\ \isavar{sOmg}\ {\isasymLongrightarrow}\ \isaconst{gsetW{\isachardot}{\kern0pt}gz{\isacharunderscore}{\kern0pt}J}\ \isavar{sS}\ \isavar{sEq}\ \isavar{sMem}\ \isavar{sAll}\ \isavar{ent}\ \isavar{{\isasymGamma}}\ {\isacharparenleft}{\kern0pt}\isaconst{zf{\isacharunderscore}{\kern0pt}syntax{\isachardot}{\kern0pt}zf{\isacharunderscore}{\kern0pt}inf}\ {\isasymlbrace}\isaconst{roNot}{\isasymrbrace}\ {\isasymlbrace}\isaconst{roOr}{\isasymrbrace}\ {\isasymlbrace}\isaconst{roEq}{\isasymrbrace}\ {\isadigit{1}}{\isadigit{0}}\ {\isadigit{1}}{\isadigit{1}}{\isacharparenright}{\kern0pt}}%
}%
\SNIP{Hybrids-Paper-Statements:thm:gz-inf-inst+1-0}{%
\isakeywordONE{thm}\isamarkupfalse%
\ gz{\isacharunderscore}{\kern0pt}inf{\isacharunderscore}{\kern0pt}inst%
\isanewline%
}%
\SNIP{Hybrids-Paper-Statements:thm:gz-inf-inst+1-1}{%
\isa{{\isasymlbrakk}\isaconst{gzaW{\isacharunderscore}{\kern0pt}inf}\ \isavar{sS}\ \isavar{sEq}\ \isavar{sMem}\ \isavar{sAll}\ \isavar{W}\ \isavar{HS}\ \isavar{ent}\ \isavar{sEmp}\ \isavar{sPair}\ \isavar{sUni}\ \isavar{sOmg}{\isacharsemicolon}{\kern0pt}\ \isaconst{wfcW}\ \isavar{W}\ \isavar{{\isasymDelta}}{\isasymrbrakk}\ {\isasymLongrightarrow}\ \isavar{ent}\ \isavar{{\isasymDelta}}\ {\isacharparenleft}{\kern0pt}\isaconst{gset{\isacharunderscore}{\kern0pt}ops{\isachardot}{\kern0pt}gz{\isacharunderscore}{\kern0pt}tr}\ \isavar{sEq}\ \isavar{sMem}\ \isavar{sAll}\ {\isacharparenleft}{\kern0pt}\isaconst{zf{\isacharunderscore}{\kern0pt}syntax{\isachardot}{\kern0pt}zf{\isacharunderscore}{\kern0pt}inf}\ {\isasymlbrace}\isaconst{roNot}{\isasymrbrace}\ {\isasymlbrace}\isaconst{roOr}{\isasymrbrace}\ {\isasymlbrace}\isaconst{roEq}{\isasymrbrace}\ {\isadigit{1}}{\isadigit{0}}\ {\isadigit{1}}{\isadigit{1}}{\isacharparenright}{\kern0pt}{\isacharparenright}{\kern0pt}}%
}%
\SNIP{Hybrids-Paper-Statements:thm:gza-suc-iff+1-0}{%
\isakeywordONE{thm}\isamarkupfalse%
\ gza{\isacharunderscore}{\kern0pt}suc{\isacharunderscore}{\kern0pt}iff%
\isanewline%
}%
\SNIP{Hybrids-Paper-Statements:thm:gza-suc-iff+1-1}{%
\isa{{\isasymlbrakk}\isaconst{gzaW{\isacharunderscore}{\kern0pt}inf}\ \isavar{sS}\ \isavar{sEq}\ \isavar{sMem}\ \isavar{sAll}\ \isavar{W}\ \isavar{HS}\ \isavar{ent}\ \isavar{sEmp}\ \isavar{sPair}\ \isavar{sUni}\ \isavar{sOmg}{\isacharsemicolon}{\kern0pt}\ \isavar{ent}\ \isavar{{\isasymDelta}}\ {\isacharparenleft}{\kern0pt}\isavar{sS}\ \isavar{x}{\isacharparenright}{\kern0pt}{\isacharsemicolon}{\kern0pt}\ \isavar{ent}\ \isavar{{\isasymDelta}}\ {\isacharparenleft}{\kern0pt}\isavar{sS}\ \isavar{z}{\isacharparenright}{\kern0pt}{\isacharsemicolon}{\kern0pt}\ \isaconst{wfcW}\ \isavar{W}\ \isavar{{\isasymDelta}}{\isasymrbrakk}\ {\isasymLongrightarrow}\ \isavar{ent}\ \isavar{{\isasymDelta}}\ {\isacharparenleft}{\kern0pt}\isavar{sMem}\ \isavar{z}\ {\isacharparenleft}{\kern0pt}\isavar{sUni}\ {\isacharparenleft}{\kern0pt}\isavar{sPair}\ \isavar{x}\ {\isacharparenleft}{\kern0pt}\isavar{sPair}\ \isavar{x}\ \isavar{x}{\isacharparenright}{\kern0pt}{\isacharparenright}{\kern0pt}{\isacharparenright}{\kern0pt}\ \isactrlbold {\isasymlongleftrightarrow}\ \isavar{sMem}\ \isavar{z}\ \isavar{x}\ \isactrlbold {\isasymor}\ \isavar{sEq}\ \isavar{z}\ \isavar{x}{\isacharparenright}{\kern0pt}}%
}%
\SNIP{Hybrids-Paper-Statements:context:gzaW-pair+1-0}{%
\isakeywordONE{context}\isamarkupfalse%
\ gzaW{\isacharunderscore}{\kern0pt}pair%
}%
\SNIP{Hybrids-Paper-Statements:thm:gz-ax-pair+1-0}{%
\isakeywordONE{thm}\isamarkupfalse%
\ gz{\isacharunderscore}{\kern0pt}ax{\isacharunderscore}{\kern0pt}pair%
\isanewline%
}%
\SNIP{Hybrids-Paper-Statements:thm:gz-ax-pair+1-1}{%
\isa{\isaconst{gzaW{\isacharunderscore}{\kern0pt}pair}\ \isavar{sS}\ \isavar{sEq}\ \isavar{sMem}\ \isavar{sAll}\ \isavar{W}\ \isavar{HS}\ \isavar{ent}\ \isavar{sEmp}\ \isavar{sPair}\ {\isasymLongrightarrow}\ \isaconst{gsetW{\isachardot}{\kern0pt}gz{\isacharunderscore}{\kern0pt}J}\ \isavar{sS}\ \isavar{sEq}\ \isavar{sMem}\ \isavar{sAll}\ \isavar{ent}\ \isavar{{\isasymGamma}}\ {\isacharparenleft}{\kern0pt}\isaconst{zf{\isacharunderscore}{\kern0pt}syntax{\isachardot}{\kern0pt}zf{\isacharunderscore}{\kern0pt}pair}\ {\isasymlbrace}\isaconst{roNot}{\isasymrbrace}\ {\isasymlbrace}\isaconst{roOr}{\isasymrbrace}\ {\isasymlbrace}\isaconst{roEq}{\isasymrbrace}\ {\isadigit{1}}{\isadigit{0}}\ {\isadigit{1}}{\isadigit{1}}{\isacharparenright}{\kern0pt}}%
}%
\SNIP{Hybrids-Paper-Statements:thm:gz-pair-inst+1-0}{%
\isakeywordONE{thm}\isamarkupfalse%
\ gz{\isacharunderscore}{\kern0pt}pair{\isacharunderscore}{\kern0pt}inst%
\isanewline%
}%
\SNIP{Hybrids-Paper-Statements:thm:gz-pair-inst+1-1}{%
\isa{{\isasymlbrakk}\isaconst{gzaW{\isacharunderscore}{\kern0pt}pair}\ \isavar{sS}\ \isavar{sEq}\ \isavar{sMem}\ \isavar{sAll}\ \isavar{W}\ \isavar{HS}\ \isavar{ent}\ \isavar{sEmp}\ \isavar{sPair}{\isacharsemicolon}{\kern0pt}\ \isaconst{wfcW}\ \isavar{W}\ \isavar{{\isasymDelta}}{\isasymrbrakk}\ {\isasymLongrightarrow}\ \isavar{ent}\ \isavar{{\isasymDelta}}\ {\isacharparenleft}{\kern0pt}\isaconst{gset{\isacharunderscore}{\kern0pt}ops{\isachardot}{\kern0pt}gz{\isacharunderscore}{\kern0pt}tr}\ \isavar{sEq}\ \isavar{sMem}\ \isavar{sAll}\ {\isacharparenleft}{\kern0pt}\isaconst{zf{\isacharunderscore}{\kern0pt}syntax{\isachardot}{\kern0pt}zf{\isacharunderscore}{\kern0pt}pair}\ {\isasymlbrace}\isaconst{roNot}{\isasymrbrace}\ {\isasymlbrace}\isaconst{roOr}{\isasymrbrace}\ {\isasymlbrace}\isaconst{roEq}{\isasymrbrace}\ {\isadigit{1}}{\isadigit{0}}\ {\isadigit{1}}{\isadigit{1}}{\isacharparenright}{\kern0pt}{\isacharparenright}{\kern0pt}}%
}%
\SNIP{Hybrids-Paper-Statements:context:gzaW-pow+1-0}{%
\isakeywordONE{context}\isamarkupfalse%
\ gzaW{\isacharunderscore}{\kern0pt}pow%
}%
\SNIP{Hybrids-Paper-Statements:thm:gz-ax-pow+1-0}{%
\isakeywordONE{thm}\isamarkupfalse%
\ gz{\isacharunderscore}{\kern0pt}ax{\isacharunderscore}{\kern0pt}pow%
\isanewline%
}%
\SNIP{Hybrids-Paper-Statements:thm:gz-ax-pow+1-1}{%
\isa{\isaconst{gzaW{\isacharunderscore}{\kern0pt}pow}\ \isavar{sS}\ \isavar{sEq}\ \isavar{sMem}\ \isavar{sAll}\ \isavar{W}\ \isavar{HS}\ \isavar{ent}\ \isavar{sEmp}\ \isavar{sPow}\ {\isasymLongrightarrow}\ \isaconst{gsetW{\isachardot}{\kern0pt}gz{\isacharunderscore}{\kern0pt}J}\ \isavar{sS}\ \isavar{sEq}\ \isavar{sMem}\ \isavar{sAll}\ \isavar{ent}\ \isavar{{\isasymGamma}}\ {\isacharparenleft}{\kern0pt}\isaconst{zf{\isacharunderscore}{\kern0pt}syntax{\isachardot}{\kern0pt}zf{\isacharunderscore}{\kern0pt}pow}\ {\isasymlbrace}\isaconst{roNot}{\isasymrbrace}\ {\isasymlbrace}\isaconst{roOr}{\isasymrbrace}\ {\isadigit{1}}{\isadigit{0}}\ {\isadigit{1}}{\isadigit{1}}{\isacharparenright}{\kern0pt}}%
}%
\SNIP{Hybrids-Paper-Statements:thm:gz-pow-inst+1-0}{%
\isakeywordONE{thm}\isamarkupfalse%
\ gz{\isacharunderscore}{\kern0pt}pow{\isacharunderscore}{\kern0pt}inst%
\isanewline%
}%
\SNIP{Hybrids-Paper-Statements:thm:gz-pow-inst+1-1}{%
\isa{{\isasymlbrakk}\isaconst{gzaW{\isacharunderscore}{\kern0pt}pow}\ \isavar{sS}\ \isavar{sEq}\ \isavar{sMem}\ \isavar{sAll}\ \isavar{W}\ \isavar{HS}\ \isavar{ent}\ \isavar{sEmp}\ \isavar{sPow}{\isacharsemicolon}{\kern0pt}\ \isaconst{wfcW}\ \isavar{W}\ \isavar{{\isasymDelta}}{\isasymrbrakk}\ {\isasymLongrightarrow}\ \isavar{ent}\ \isavar{{\isasymDelta}}\ {\isacharparenleft}{\kern0pt}\isaconst{gset{\isacharunderscore}{\kern0pt}ops{\isachardot}{\kern0pt}gz{\isacharunderscore}{\kern0pt}tr}\ \isavar{sEq}\ \isavar{sMem}\ \isavar{sAll}\ {\isacharparenleft}{\kern0pt}\isaconst{zf{\isacharunderscore}{\kern0pt}syntax{\isachardot}{\kern0pt}zf{\isacharunderscore}{\kern0pt}pow}\ {\isasymlbrace}\isaconst{roNot}{\isasymrbrace}\ {\isasymlbrace}\isaconst{roOr}{\isasymrbrace}\ {\isadigit{1}}{\isadigit{0}}\ {\isadigit{1}}{\isadigit{1}}{\isacharparenright}{\kern0pt}{\isacharparenright}{\kern0pt}}%
}%
\SNIP{Hybrids-Paper-Statements:thm:gza-sub-TB+1-0}{%
\isakeywordONE{thm}\isamarkupfalse%
\ gza{\isacharunderscore}{\kern0pt}sub{\isacharunderscore}{\kern0pt}TB%
\isanewline%
}%
\SNIP{Hybrids-Paper-Statements:thm:gza-sub-TB+1-1}{%
\isa{{\isasymlbrakk}\isaconst{gzaW{\isacharunderscore}{\kern0pt}pow}\ \isavar{sS}\ \isavar{sEq}\ \isavar{sMem}\ \isavar{sAll}\ \isavar{W}\ \isavar{HS}\ \isavar{ent}\ \isavar{sEmp}\ \isavar{sPow}{\isacharsemicolon}{\kern0pt}\ \isaconst{wfcW}\ \isavar{W}\ \isavar{{\isasymDelta}}{\isacharsemicolon}{\kern0pt}\ \isavar{ent}\ \isavar{{\isasymDelta}}\ {\isacharparenleft}{\kern0pt}\isavar{sS}\ \isavar{a}{\isacharparenright}{\kern0pt}{\isacharsemicolon}{\kern0pt}\ \isavar{ent}\ \isavar{{\isasymDelta}}\ {\isacharparenleft}{\kern0pt}\isavar{sS}\ \isavar{b}{\isacharparenright}{\kern0pt}{\isasymrbrakk}\ {\isasymLongrightarrow}\ \isavar{ent}\ \isavar{{\isasymDelta}}\ {\isacharparenleft}{\kern0pt}\isaconst{gset{\isacharunderscore}{\kern0pt}ops{\isachardot}{\kern0pt}sSub}\ \isavar{sMem}\ \isavar{sAll}\ \isavar{a}\ \isavar{b}\ \isactrlbold B{\isacharparenright}{\kern0pt}}%
}%
\SNIP{Hybrids-Paper-Statements:context:gzfW-core+1-0}{%
\isakeywordONE{context}\isamarkupfalse%
\ gzfW{\isacharunderscore}{\kern0pt}core%
}%
\SNIP{Hybrids-Paper-Statements:thm:gz-ax-rep+1-0}{%
\isakeywordONE{thm}\isamarkupfalse%
\ gz{\isacharunderscore}{\kern0pt}ax{\isacharunderscore}{\kern0pt}rep%
\isanewline%
}%
\SNIP{Hybrids-Paper-Statements:thm:gz-ax-rep+1-1}{%
\isa{{\isasymlbrakk}\isaconst{gzfW{\isacharunderscore}{\kern0pt}core}\ \isavar{sS}\ \isavar{sEq}\ \isavar{sMem}\ \isavar{sAll}\ \isavar{W}\ \isavar{HS}\ \isavar{ent}\ \isavar{sEmp}\ \isavar{sPair}\ \isavar{sUni}\ \isavar{sPow}\ \isavar{sSep}\ \isavar{sRep}\ \isavar{sCh}{\isacharsemicolon}{\kern0pt}\ \isaconst{zf{\isacharunderscore}{\kern0pt}syntax{\isachardot}{\kern0pt}zz{\isacharunderscore}{\kern0pt}zwf}\ {\isasymlbrace}\isaconst{roNot}{\isasymrbrace}\ {\isasymlbrace}\isaconst{roOr}{\isasymrbrace}\ {\isasymlbrace}\isaconst{roEq}{\isasymrbrace}\ {\isadigit{1}}{\isadigit{0}}\ {\isadigit{1}}{\isadigit{1}}\ {\isacharparenleft}{\kern0pt}\isaconst{zf{\isacharunderscore}{\kern0pt}syntax{\isachardot}{\kern0pt}zf{\isacharunderscore}{\kern0pt}rep}\ {\isasymlbrace}\isaconst{roNot}{\isasymrbrace}\ {\isasymlbrace}\isaconst{roOr}{\isasymrbrace}\ {\isasymlbrace}\isaconst{roEq}{\isasymrbrace}\ {\isadigit{1}}{\isadigit{0}}\ {\isadigit{1}}{\isadigit{1}}\ \isavar{{\isasymphi}}{\isacharparenright}{\kern0pt}{\isasymrbrakk}\ {\isasymLongrightarrow}\ \isaconst{gsetW{\isachardot}{\kern0pt}gz{\isacharunderscore}{\kern0pt}J}\ \isavar{sS}\ \isavar{sEq}\ \isavar{sMem}\ \isavar{sAll}\ \isavar{ent}\ \isavar{{\isasymGamma}}\ {\isacharparenleft}{\kern0pt}\isaconst{zf{\isacharunderscore}{\kern0pt}syntax{\isachardot}{\kern0pt}zf{\isacharunderscore}{\kern0pt}rep}\ {\isasymlbrace}\isaconst{roNot}{\isasymrbrace}\ {\isasymlbrace}\isaconst{roOr}{\isasymrbrace}\ {\isasymlbrace}\isaconst{roEq}{\isasymrbrace}\ {\isadigit{1}}{\isadigit{0}}\ {\isadigit{1}}{\isadigit{1}}\ \isavar{{\isasymphi}}{\isacharparenright}{\kern0pt}}%
}%
\SNIP{Hybrids-Paper-Statements:thm:gz-ch-inst-ext+1-0}{%
\isakeywordONE{thm}\isamarkupfalse%
\ gz{\isacharunderscore}{\kern0pt}ch{\isacharunderscore}{\kern0pt}inst{\isacharunderscore}{\kern0pt}ext%
\isanewline%
}%
\SNIP{Hybrids-Paper-Statements:thm:gz-ch-inst-ext+1-1}{%
\isa{{\isasymlbrakk}\isaconst{gzfW{\isacharunderscore}{\kern0pt}core}\ \isavar{sS}\ \isavar{sEq}\ \isavar{sMem}\ \isavar{sAll}\ \isavar{W}\ \isavar{HS}\ \isavar{ent}\ \isavar{sEmp}\ \isavar{sPair}\ \isavar{sUni}\ \isavar{sPow}\ \isavar{sSep}\ \isavar{sRep}\ \isavar{sCh}{\isacharsemicolon}{\kern0pt}\ \isaconst{wfcW}\ \isavar{W}\ \isavar{{\isasymDelta}}{\isacharsemicolon}{\kern0pt}\ \isavar{ent}\ \isavar{{\isasymDelta}}\ {\isacharparenleft}{\kern0pt}\isavar{sS}\ \isavar{u}{\isacharparenright}{\kern0pt}{\isacharsemicolon}{\kern0pt}\ {\isasymAnd}\isabound{{\isasymDelta}{\isacharprime}{\kern0pt}}\ \isabound{y}{\isachardot}{\kern0pt}\ {\isasymlbrakk}\isaconst{wfcW}\ \isavar{W}\ \isabound{{\isasymDelta}{\isacharprime}{\kern0pt}}{\isacharsemicolon}{\kern0pt}\ {\isasymAnd}\isabound{{\isasymphi}}{\isachardot}{\kern0pt}\ \isavar{ent}\ \isavar{{\isasymDelta}}\ \isabound{{\isasymphi}}\ {\isasymLongrightarrow}\ \isavar{ent}\ \isabound{{\isasymDelta}{\isacharprime}{\kern0pt}}\ \isabound{{\isasymphi}}{\isacharsemicolon}{\kern0pt}\ \isavar{ent}\ \isabound{{\isasymDelta}{\isacharprime}{\kern0pt}}\ {\isacharparenleft}{\kern0pt}\isavar{sS}\ \isabound{y}{\isacharparenright}{\kern0pt}{\isasymrbrakk}\ {\isasymLongrightarrow}\ \isavar{ent}\ \isabound{{\isasymDelta}{\isacharprime}{\kern0pt}}\ {\isacharparenleft}{\kern0pt}\isaconst{gzms}\ {\isacharbrackleft}{\kern0pt}\isavar{u}{\isacharcomma}{\kern0pt}\ \isabound{y}{\isacharbrackright}{\kern0pt}\ {\isasymdownharpoonleft}\ \isavar{{\isasympsi}}\ \isactrlbold B{\isacharparenright}{\kern0pt}{\isacharsemicolon}{\kern0pt}\ \isavar{ent}\ \isavar{{\isasymDelta}}\ {\isacharparenleft}{\kern0pt}\isaconst{gzms}\ {\isacharbrackleft}{\kern0pt}\isavar{u}{\isacharbrackright}{\kern0pt}\ {\isasymdownharpoonleft}\ {\isacharparenleft}{\kern0pt}\isactrlbold {\isasymnot}\isavar{sAll}\ {\isacharparenleft}{\kern0pt}\isactrlbold {\isasymlambda}{\isacharparenleft}{\kern0pt}\isactrlbold {\isasymnot}\isaconst{gzsw}\ {\isasymdownharpoonleft}\ \isavar{{\isasympsi}}{\isacharparenright}{\kern0pt}{\isacharparenright}{\kern0pt}{\isacharparenright}{\kern0pt}{\isacharparenright}{\kern0pt}{\isasymrbrakk}\ {\isasymLongrightarrow}\ \isavar{ent}\ \isavar{{\isasymDelta}}\ {\isacharparenleft}{\kern0pt}\isavar{sS}\ {\isacharparenleft}{\kern0pt}\isavar{sCh}\ {\isacharparenleft}{\kern0pt}\isactrlbold {\isasymlambda}\isaconst{subf{\isacharunderscore}{\kern0pt}lift}\ {\isadigit{0}}\ {\isadigit{1}}\ {\isacharparenleft}{\kern0pt}\isaconst{gzms}\ {\isacharbrackleft}{\kern0pt}\isavar{u}{\isacharbrackright}{\kern0pt}{\isacharparenright}{\kern0pt}\ {\isasymdownharpoonleft}\ \isaconst{gzsw}\ {\isasymdownharpoonleft}\ \isavar{{\isasympsi}}{\isacharparenright}{\kern0pt}{\isacharparenright}{\kern0pt}{\isacharparenright}{\kern0pt}\isasep\isanewline%
}%
\SNIP{Hybrids-Paper-Statements:thm:gz-ch-inst-ext+1-2}{%
{\isasymlbrakk}\isaconst{gzfW{\isacharunderscore}{\kern0pt}core}\ \isavar{sS}\ \isavar{sEq}\ \isavar{sMem}\ \isavar{sAll}\ \isavar{W}\ \isavar{HS}\ \isavar{ent}\ \isavar{sEmp}\ \isavar{sPair}\ \isavar{sUni}\ \isavar{sPow}\ \isavar{sSep}\ \isavar{sRep}\ \isavar{sCh}{\isacharsemicolon}{\kern0pt}\ \isaconst{wfcW}\ \isavar{W}\ \isavar{{\isasymDelta}}{\isacharsemicolon}{\kern0pt}\ \isavar{ent}\ \isavar{{\isasymDelta}}\ {\isacharparenleft}{\kern0pt}\isavar{sS}\ \isavar{u}{\isacharparenright}{\kern0pt}{\isacharsemicolon}{\kern0pt}\ {\isasymAnd}\isabound{{\isasymDelta}{\isacharprime}{\kern0pt}}\ \isabound{y}{\isachardot}{\kern0pt}\ {\isasymlbrakk}\isaconst{wfcW}\ \isavar{W}\ \isabound{{\isasymDelta}{\isacharprime}{\kern0pt}}{\isacharsemicolon}{\kern0pt}\ {\isasymAnd}\isabound{{\isasymphi}}{\isachardot}{\kern0pt}\ \isavar{ent}\ \isavar{{\isasymDelta}}\ \isabound{{\isasymphi}}\ {\isasymLongrightarrow}\ \isavar{ent}\ \isabound{{\isasymDelta}{\isacharprime}{\kern0pt}}\ \isabound{{\isasymphi}}{\isacharsemicolon}{\kern0pt}\ \isavar{ent}\ \isabound{{\isasymDelta}{\isacharprime}{\kern0pt}}\ {\isacharparenleft}{\kern0pt}\isavar{sS}\ \isabound{y}{\isacharparenright}{\kern0pt}{\isasymrbrakk}\ {\isasymLongrightarrow}\ \isavar{ent}\ \isabound{{\isasymDelta}{\isacharprime}{\kern0pt}}\ {\isacharparenleft}{\kern0pt}\isaconst{gzms}\ {\isacharbrackleft}{\kern0pt}\isavar{u}{\isacharcomma}{\kern0pt}\ \isabound{y}{\isacharbrackright}{\kern0pt}\ {\isasymdownharpoonleft}\ \isavar{{\isasympsi}}\ \isactrlbold B{\isacharparenright}{\kern0pt}{\isacharsemicolon}{\kern0pt}\ \isavar{ent}\ \isavar{{\isasymDelta}}\ {\isacharparenleft}{\kern0pt}\isaconst{gzms}\ {\isacharbrackleft}{\kern0pt}\isavar{u}{\isacharbrackright}{\kern0pt}\ {\isasymdownharpoonleft}\ {\isacharparenleft}{\kern0pt}\isactrlbold {\isasymnot}\isavar{sAll}\ {\isacharparenleft}{\kern0pt}\isactrlbold {\isasymlambda}{\isacharparenleft}{\kern0pt}\isactrlbold {\isasymnot}\isaconst{gzsw}\ {\isasymdownharpoonleft}\ \isavar{{\isasympsi}}{\isacharparenright}{\kern0pt}{\isacharparenright}{\kern0pt}{\isacharparenright}{\kern0pt}{\isacharparenright}{\kern0pt}{\isasymrbrakk}\ {\isasymLongrightarrow}\ \isavar{ent}\ \isavar{{\isasymDelta}}\ {\isacharparenleft}{\kern0pt}\isaconst{gzms}\ {\isacharbrackleft}{\kern0pt}\isavar{u}{\isacharcomma}{\kern0pt}\ \isavar{sCh}\ {\isacharparenleft}{\kern0pt}\isactrlbold {\isasymlambda}\isaconst{subf{\isacharunderscore}{\kern0pt}lift}\ {\isadigit{0}}\ {\isadigit{1}}\ {\isacharparenleft}{\kern0pt}\isaconst{gzms}\ {\isacharbrackleft}{\kern0pt}\isavar{u}{\isacharbrackright}{\kern0pt}{\isacharparenright}{\kern0pt}\ {\isasymdownharpoonleft}\ \isaconst{gzsw}\ {\isasymdownharpoonleft}\ \isavar{{\isasympsi}}{\isacharparenright}{\kern0pt}{\isacharbrackright}{\kern0pt}\ {\isasymdownharpoonleft}\ \isavar{{\isasympsi}}{\isacharparenright}{\kern0pt}\isasep\isanewline%
}%
\SNIP{Hybrids-Paper-Statements:thm:gz-ch-inst-ext+1-3}{%
{\isasymlbrakk}\isaconst{gzfW{\isacharunderscore}{\kern0pt}core}\ \isavar{sS}\ \isavar{sEq}\ \isavar{sMem}\ \isavar{sAll}\ \isavar{W}\ \isavar{HS}\ \isavar{ent}\ \isavar{sEmp}\ \isavar{sPair}\ \isavar{sUni}\ \isavar{sPow}\ \isavar{sSep}\ \isavar{sRep}\ \isavar{sCh}{\isacharsemicolon}{\kern0pt}\ \isaconst{wfcW}\ \isavar{W}\ \isavar{{\isasymDelta}}{\isacharsemicolon}{\kern0pt}\ \isavar{ent}\ \isavar{{\isasymDelta}}\ {\isacharparenleft}{\kern0pt}\isavar{sS}\ \isavar{u}{\isacharparenright}{\kern0pt}{\isacharsemicolon}{\kern0pt}\ {\isasymAnd}\isabound{{\isasymDelta}{\isacharprime}{\kern0pt}}\ \isabound{y}{\isachardot}{\kern0pt}\ {\isasymlbrakk}\isaconst{wfcW}\ \isavar{W}\ \isabound{{\isasymDelta}{\isacharprime}{\kern0pt}}{\isacharsemicolon}{\kern0pt}\ {\isasymAnd}\isabound{{\isasymphi}}{\isachardot}{\kern0pt}\ \isavar{ent}\ \isavar{{\isasymDelta}}\ \isabound{{\isasymphi}}\ {\isasymLongrightarrow}\ \isavar{ent}\ \isabound{{\isasymDelta}{\isacharprime}{\kern0pt}}\ \isabound{{\isasymphi}}{\isacharsemicolon}{\kern0pt}\ \isavar{ent}\ \isabound{{\isasymDelta}{\isacharprime}{\kern0pt}}\ {\isacharparenleft}{\kern0pt}\isavar{sS}\ \isabound{y}{\isacharparenright}{\kern0pt}{\isasymrbrakk}\ {\isasymLongrightarrow}\ \isavar{ent}\ \isabound{{\isasymDelta}{\isacharprime}{\kern0pt}}\ {\isacharparenleft}{\kern0pt}\isaconst{gzms}\ {\isacharbrackleft}{\kern0pt}\isavar{u}{\isacharcomma}{\kern0pt}\ \isabound{y}{\isacharbrackright}{\kern0pt}\ {\isasymdownharpoonleft}\ \isavar{{\isasympsi}}\ \isactrlbold B{\isacharparenright}{\kern0pt}{\isacharsemicolon}{\kern0pt}\ \isavar{ent}\ \isavar{{\isasymDelta}}\ {\isacharparenleft}{\kern0pt}\isaconst{gzms}\ {\isacharbrackleft}{\kern0pt}\isavar{u}{\isacharbrackright}{\kern0pt}\ {\isasymdownharpoonleft}\ {\isacharparenleft}{\kern0pt}\isactrlbold {\isasymnot}\isavar{sAll}\ {\isacharparenleft}{\kern0pt}\isactrlbold {\isasymlambda}{\isacharparenleft}{\kern0pt}\isactrlbold {\isasymnot}\isaconst{gzsw}\ {\isasymdownharpoonleft}\ \isavar{{\isasympsi}}{\isacharparenright}{\kern0pt}{\isacharparenright}{\kern0pt}{\isacharparenright}{\kern0pt}{\isacharparenright}{\kern0pt}{\isasymrbrakk}\ {\isasymLongrightarrow}\ \isavar{ent}\ \isavar{{\isasymDelta}}\ {\isacharparenleft}{\kern0pt}\isavar{sEq}\ {\isacharparenleft}{\kern0pt}{\isacharparenleft}{\kern0pt}\isactrlbold {\isasymlambda}\isavar{sCh}\ {\isacharparenleft}{\kern0pt}\isactrlbold {\isasymlambda}\isaconst{gzsw}\ {\isasymdownharpoonleft}\ \isavar{{\isasympsi}}{\isacharparenright}{\kern0pt}{\isacharparenright}{\kern0pt}\ \isactrlbold {\isasymcdot}\ \isavar{u}{\isacharparenright}{\kern0pt}\ {\isacharparenleft}{\kern0pt}\isavar{sCh}\ {\isacharparenleft}{\kern0pt}\isactrlbold {\isasymlambda}\isaconst{subf{\isacharunderscore}{\kern0pt}lift}\ {\isadigit{0}}\ {\isadigit{1}}\ {\isacharparenleft}{\kern0pt}\isaconst{gzms}\ {\isacharbrackleft}{\kern0pt}\isavar{u}{\isacharbrackright}{\kern0pt}{\isacharparenright}{\kern0pt}\ {\isasymdownharpoonleft}\ \isaconst{gzsw}\ {\isasymdownharpoonleft}\ \isavar{{\isasympsi}}{\isacharparenright}{\kern0pt}{\isacharparenright}{\kern0pt}{\isacharparenright}{\kern0pt}}%
}%
\SNIP{Hybrids-Paper-Statements:thm:gz-dec-tr+1-0}{%
\isakeywordONE{thm}\isamarkupfalse%
\ gz{\isacharunderscore}{\kern0pt}dec{\isacharunderscore}{\kern0pt}tr%
\isanewline%
}%
\SNIP{Hybrids-Paper-Statements:thm:gz-dec-tr+1-1}{%
\isa{{\isasymlbrakk}\isaconst{gzfW{\isacharunderscore}{\kern0pt}core}\ \isavar{sS}\ \isavar{sEq}\ \isavar{sMem}\ \isavar{sAll}\ \isavar{W}\ \isavar{HS}\ \isavar{ent}\ \isavar{sEmp}\ \isavar{sPair}\ \isavar{sUni}\ \isavar{sPow}\ \isavar{sSep}\ \isavar{sRep}\ \isavar{sCh}{\isacharsemicolon}{\kern0pt}\ \isaconst{zf{\isacharunderscore}{\kern0pt}syntax{\isachardot}{\kern0pt}zz{\isacharunderscore}{\kern0pt}zwf}\ {\isasymlbrace}\isaconst{roNot}{\isasymrbrace}\ {\isasymlbrace}\isaconst{roOr}{\isasymrbrace}\ {\isasymlbrace}\isaconst{roEq}{\isasymrbrace}\ {\isadigit{1}}{\isadigit{0}}\ {\isadigit{1}}{\isadigit{1}}\ \isavar{a}{\isacharsemicolon}{\kern0pt}\ \isaconst{wfcW}\ \isavar{W}\ \isavar{{\isasymDelta}}{\isacharsemicolon}{\kern0pt}\ \isaconst{gset{\isacharunderscore}{\kern0pt}sigW{\isachardot}{\kern0pt}gzTh}\ \isavar{sS}\ \isavar{X}\ {\isacharbar}{\kern0pt}{\isasymsubseteq}{\isacharbar}{\kern0pt}\ \isavar{{\isasymDelta}}{\isacharsemicolon}{\kern0pt}\ {\isasymAnd}\isabound{i}{\isachardot}{\kern0pt}\ \isaconst{free}\ \isabound{i}\ \isavar{a}\ {\isasymLongrightarrow}\ \isabound{i}\ {\isacharbar}{\kern0pt}{\isasymin}{\isacharbar}{\kern0pt}\ \isavar{X}{\isasymrbrakk}\ {\isasymLongrightarrow}\ \isavar{ent}\ \isavar{{\isasymDelta}}\ {\isacharparenleft}{\kern0pt}\isaconst{gset{\isacharunderscore}{\kern0pt}ops{\isachardot}{\kern0pt}gz{\isacharunderscore}{\kern0pt}tr}\ \isavar{sEq}\ \isavar{sMem}\ \isavar{sAll}\ \isavar{a}\ \isactrlbold B{\isacharparenright}{\kern0pt}}%
}%
\SNIP{Hybrids-Paper-Statements:thm:gz-rep-gate-ext+1-0}{%
\isakeywordONE{thm}\isamarkupfalse%
\ gz{\isacharunderscore}{\kern0pt}rep{\isacharunderscore}{\kern0pt}gate{\isacharunderscore}{\kern0pt}ext%
\isanewline%
}%
\SNIP{Hybrids-Paper-Statements:thm:gz-rep-gate-ext+1-1}{%
\isa{{\isasymlbrakk}\isaconst{gzfW{\isacharunderscore}{\kern0pt}core}\ \isavar{sS}\ \isavar{sEq}\ \isavar{sMem}\ \isavar{sAll}\ \isavar{W}\ \isavar{HS}\ \isavar{ent}\ \isavar{sEmp}\ \isavar{sPair}\ \isavar{sUni}\ \isavar{sPow}\ \isavar{sSep}\ \isavar{sRep}\ \isavar{sCh}{\isacharsemicolon}{\kern0pt}\ \isaconst{wfcW}\ \isavar{W}\ \isavar{{\isasymDelta}}{\isacharsemicolon}{\kern0pt}\ \isavar{ent}\ \isavar{{\isasymDelta}}\ {\isacharparenleft}{\kern0pt}\isavar{sS}\ \isavar{A}{\isacharparenright}{\kern0pt}{\isacharsemicolon}{\kern0pt}\ \isavar{W}\ \isavar{{\isasympsi}}{\isacharsemicolon}{\kern0pt}\ {\isasymAnd}\isabound{{\isasymDelta}{\isacharprime}{\kern0pt}}\ \isabound{x}{\isachardot}{\kern0pt}\ {\isasymlbrakk}\isaconst{wfcW}\ \isavar{W}\ \isabound{{\isasymDelta}{\isacharprime}{\kern0pt}}{\isacharsemicolon}{\kern0pt}\ {\isasymAnd}\isabound{{\isasymphi}}{\isachardot}{\kern0pt}\ \isavar{ent}\ \isavar{{\isasymDelta}}\ \isabound{{\isasymphi}}\ {\isasymLongrightarrow}\ \isavar{ent}\ \isabound{{\isasymDelta}{\isacharprime}{\kern0pt}}\ \isabound{{\isasymphi}}{\isacharsemicolon}{\kern0pt}\ \isavar{ent}\ \isabound{{\isasymDelta}{\isacharprime}{\kern0pt}}\ {\isacharparenleft}{\kern0pt}\isavar{sS}\ \isabound{x}{\isacharparenright}{\kern0pt}{\isasymrbrakk}\ {\isasymLongrightarrow}\ \isavar{ent}\ \isabound{{\isasymDelta}{\isacharprime}{\kern0pt}}\ {\isacharparenleft}{\kern0pt}\isaconst{gzms}\ {\isacharbrackleft}{\kern0pt}\isabound{x}{\isacharbrackright}{\kern0pt}\ {\isasymdownharpoonleft}\ {\isacharparenleft}{\kern0pt}\isactrlbold {\isasymnot}\isavar{sAll}\ {\isacharparenleft}{\kern0pt}\isactrlbold {\isasymlambda}{\isacharparenleft}{\kern0pt}\isactrlbold {\isasymnot}\isaconst{gzsw}\ {\isasymdownharpoonleft}\ \isavar{{\isasympsi}}{\isacharparenright}{\kern0pt}{\isacharparenright}{\kern0pt}{\isacharparenright}{\kern0pt}\ \isactrlbold B{\isacharparenright}{\kern0pt}{\isacharsemicolon}{\kern0pt}\ {\isasymAnd}\isabound{{\isasymDelta}{\isacharprime}{\kern0pt}}\ \isabound{u}\ \isabound{y}{\isachardot}{\kern0pt}\ {\isasymlbrakk}\isaconst{wfcW}\ \isavar{W}\ \isabound{{\isasymDelta}{\isacharprime}{\kern0pt}}{\isacharsemicolon}{\kern0pt}\ {\isasymAnd}\isabound{{\isasymphi}}{\isachardot}{\kern0pt}\ \isavar{ent}\ \isavar{{\isasymDelta}}\ \isabound{{\isasymphi}}\ {\isasymLongrightarrow}\ \isavar{ent}\ \isabound{{\isasymDelta}{\isacharprime}{\kern0pt}}\ \isabound{{\isasymphi}}{\isacharsemicolon}{\kern0pt}\ \isavar{ent}\ \isabound{{\isasymDelta}{\isacharprime}{\kern0pt}}\ {\isacharparenleft}{\kern0pt}\isavar{sS}\ \isabound{u}{\isacharparenright}{\kern0pt}{\isacharsemicolon}{\kern0pt}\ \isavar{ent}\ \isabound{{\isasymDelta}{\isacharprime}{\kern0pt}}\ {\isacharparenleft}{\kern0pt}\isavar{sS}\ \isabound{y}{\isacharparenright}{\kern0pt}{\isasymrbrakk}\ {\isasymLongrightarrow}\ \isavar{ent}\ \isabound{{\isasymDelta}{\isacharprime}{\kern0pt}}\ {\isacharparenleft}{\kern0pt}\isaconst{gzms}\ {\isacharbrackleft}{\kern0pt}\isabound{u}{\isacharcomma}{\kern0pt}\ \isabound{y}{\isacharbrackright}{\kern0pt}\ {\isasymdownharpoonleft}\ \isavar{{\isasympsi}}\ \isactrlbold B{\isacharparenright}{\kern0pt}{\isasymrbrakk}\ {\isasymLongrightarrow}\ \isavar{ent}\ \isavar{{\isasymDelta}}\ {\isacharparenleft}{\kern0pt}\isaconst{gset{\isacharunderscore}{\kern0pt}ops{\isachardot}{\kern0pt}sBall}\ \isavar{sMem}\ \isavar{sAll}\ {\isacharparenleft}{\kern0pt}\isavar{sSep}\ \isavar{A}\ {\isacharparenleft}{\kern0pt}\isactrlbold {\isasymlambda}{\isacharparenleft}{\kern0pt}\isactrlbold {\isasymnot}\isavar{sAll}\ {\isacharparenleft}{\kern0pt}\isactrlbold {\isasymlambda}{\isacharparenleft}{\kern0pt}\isactrlbold {\isasymnot}\isaconst{gzsw}\ {\isasymdownharpoonleft}\ \isavar{{\isasympsi}}{\isacharparenright}{\kern0pt}{\isacharparenright}{\kern0pt}{\isacharparenright}{\kern0pt}{\isacharparenright}{\kern0pt}{\isacharparenright}{\kern0pt}\ {\isacharparenleft}{\kern0pt}\isactrlbold {\isasymlambda}\isavar{sS}\ {\isacharparenleft}{\kern0pt}{\isacharparenleft}{\kern0pt}{\isasymupharpoonleft}{\isacharparenleft}{\kern0pt}\isactrlbold {\isasymlambda}\isavar{sCh}\ {\isacharparenleft}{\kern0pt}\isactrlbold {\isasymlambda}\isaconst{gzsw}\ {\isasymdownharpoonleft}\ \isavar{{\isasympsi}}{\isacharparenright}{\kern0pt}{\isacharparenright}{\kern0pt}{\isacharparenright}{\kern0pt}\ \isactrlbold {\isasymcdot}\ \isactrlbold v\isactrlsub {\isadigit{0}}{\isacharparenright}{\kern0pt}{\isacharparenright}{\kern0pt}{\isacharparenright}{\kern0pt}}%
}%
\SNIP{Hybrids-Paper-Statements:thm:gz-rep-inst-ext+1-0}{%
\isakeywordONE{thm}\isamarkupfalse%
\ gz{\isacharunderscore}{\kern0pt}rep{\isacharunderscore}{\kern0pt}inst{\isacharunderscore}{\kern0pt}ext%
\isanewline%
}%
\SNIP{Hybrids-Paper-Statements:thm:gz-rep-inst-ext+1-1}{%
\isa{{\isasymlbrakk}\isaconst{gzfW{\isacharunderscore}{\kern0pt}core}\ \isavar{sS}\ \isavar{sEq}\ \isavar{sMem}\ \isavar{sAll}\ \isavar{W}\ \isavar{HS}\ \isavar{ent}\ \isavar{sEmp}\ \isavar{sPair}\ \isavar{sUni}\ \isavar{sPow}\ \isavar{sSep}\ \isavar{sRep}\ \isavar{sCh}{\isacharsemicolon}{\kern0pt}\ \isaconst{wfcW}\ \isavar{W}\ \isavar{{\isasymGamma}}{\isacharsemicolon}{\kern0pt}\ \isavar{W}\ \isavar{{\isasympsi}}{\isacharsemicolon}{\kern0pt}\ {\isasymAnd}\isabound{{\isasymDelta}}\ \isabound{u}\ \isabound{y}{\isachardot}{\kern0pt}\ {\isasymlbrakk}\isaconst{wfcW}\ \isavar{W}\ \isabound{{\isasymDelta}}{\isacharsemicolon}{\kern0pt}\ {\isasymAnd}\isabound{{\isasymphi}}{\isachardot}{\kern0pt}\ \isavar{ent}\ \isavar{{\isasymGamma}}\ \isabound{{\isasymphi}}\ {\isasymLongrightarrow}\ \isavar{ent}\ \isabound{{\isasymDelta}}\ \isabound{{\isasymphi}}{\isacharsemicolon}{\kern0pt}\ \isavar{ent}\ \isabound{{\isasymDelta}}\ {\isacharparenleft}{\kern0pt}\isavar{sS}\ \isabound{u}{\isacharparenright}{\kern0pt}{\isacharsemicolon}{\kern0pt}\ \isavar{ent}\ \isabound{{\isasymDelta}}\ {\isacharparenleft}{\kern0pt}\isavar{sS}\ \isabound{y}{\isacharparenright}{\kern0pt}{\isasymrbrakk}\ {\isasymLongrightarrow}\ \isavar{ent}\ \isabound{{\isasymDelta}}\ {\isacharparenleft}{\kern0pt}\isaconst{gzms}\ {\isacharbrackleft}{\kern0pt}\isabound{u}{\isacharcomma}{\kern0pt}\ \isabound{y}{\isacharbrackright}{\kern0pt}\ {\isasymdownharpoonleft}\ \isavar{{\isasympsi}}\ \isactrlbold B{\isacharparenright}{\kern0pt}{\isacharsemicolon}{\kern0pt}\ {\isasymAnd}\isabound{{\isasymDelta}}\ \isabound{x}{\isachardot}{\kern0pt}\ {\isasymlbrakk}\isaconst{wfcW}\ \isavar{W}\ \isabound{{\isasymDelta}}{\isacharsemicolon}{\kern0pt}\ {\isasymAnd}\isabound{{\isasymphi}}{\isachardot}{\kern0pt}\ \isavar{ent}\ \isavar{{\isasymGamma}}\ \isabound{{\isasymphi}}\ {\isasymLongrightarrow}\ \isavar{ent}\ \isabound{{\isasymDelta}}\ \isabound{{\isasymphi}}{\isacharsemicolon}{\kern0pt}\ \isavar{ent}\ \isabound{{\isasymDelta}}\ {\isacharparenleft}{\kern0pt}\isavar{sS}\ \isabound{x}{\isacharparenright}{\kern0pt}{\isasymrbrakk}\ {\isasymLongrightarrow}\ \isavar{ent}\ \isabound{{\isasymDelta}}\ {\isacharparenleft}{\kern0pt}\isaconst{gzms}\ {\isacharbrackleft}{\kern0pt}\isabound{x}{\isacharbrackright}{\kern0pt}\ {\isasymdownharpoonleft}\ {\isacharparenleft}{\kern0pt}\isactrlbold {\isasymnot}\isavar{sAll}\ {\isacharparenleft}{\kern0pt}\isactrlbold {\isasymlambda}{\isacharparenleft}{\kern0pt}\isactrlbold {\isasymnot}\isaconst{gzsw}\ {\isasymdownharpoonleft}\ \isavar{{\isasympsi}}{\isacharparenright}{\kern0pt}{\isacharparenright}{\kern0pt}{\isacharparenright}{\kern0pt}\ \isactrlbold B{\isacharparenright}{\kern0pt}{\isacharsemicolon}{\kern0pt}\ {\isasymAnd}\isabound{{\isasymDelta}}\ \isabound{A}{\isachardot}{\kern0pt}\ {\isasymlbrakk}\isaconst{wfcW}\ \isavar{W}\ \isabound{{\isasymDelta}}{\isacharsemicolon}{\kern0pt}\ {\isasymAnd}\isabound{{\isasymphi}}{\isachardot}{\kern0pt}\ \isavar{ent}\ \isavar{{\isasymGamma}}\ \isabound{{\isasymphi}}\ {\isasymLongrightarrow}\ \isavar{ent}\ \isabound{{\isasymDelta}}\ \isabound{{\isasymphi}}{\isacharsemicolon}{\kern0pt}\ \isavar{ent}\ \isabound{{\isasymDelta}}\ {\isacharparenleft}{\kern0pt}\isavar{sS}\ \isabound{A}{\isacharparenright}{\kern0pt}{\isasymrbrakk}\ {\isasymLongrightarrow}\ \isavar{ent}\ \isabound{{\isasymDelta}}\ {\isacharparenleft}{\kern0pt}\isaconst{gzms}\ {\isacharbrackleft}{\kern0pt}\isabound{A}{\isacharbrackright}{\kern0pt}\ {\isasymdownharpoonleft}\ \isavar{sAll}\ {\isacharparenleft}{\kern0pt}\isactrlbold {\isasymlambda}\isavar{sAll}\ {\isacharparenleft}{\kern0pt}\isactrlbold {\isasymlambda}\isavar{sAll}\ {\isacharparenleft}{\kern0pt}\isactrlbold {\isasymlambda}{\isacharparenleft}{\kern0pt}\isavar{sMem}\ {\isacharparenleft}{\kern0pt}\isaconst{trmVar}\ {\isadigit{2}}{\isacharparenright}{\kern0pt}\ {\isacharparenleft}{\kern0pt}\isaconst{trmVar}\ {\isadigit{3}}{\isacharparenright}{\kern0pt}\ \isactrlbold {\isasymand}\ \isaconst{gzop{\isadigit{2}}}\ {\isadigit{2}}\ {\isadigit{1}}\ {\isadigit{4}}\ \isavar{{\isasympsi}}\ \isactrlbold {\isasymand}\ \isaconst{gzop{\isadigit{2}}}\ {\isadigit{2}}\ {\isadigit{0}}\ {\isadigit{4}}\ \isavar{{\isasympsi}}\ \isactrlbold {\isasymlongrightarrow}\ \isavar{sEq}\ {\isacharparenleft}{\kern0pt}\isaconst{trmVar}\ {\isadigit{1}}{\isacharparenright}{\kern0pt}\ \isactrlbold v\isactrlsub {\isadigit{0}}{\isacharparenright}{\kern0pt}{\isacharparenright}{\kern0pt}{\isacharparenright}{\kern0pt}{\isacharparenright}{\kern0pt}\ \isactrlbold B{\isacharparenright}{\kern0pt}{\isacharsemicolon}{\kern0pt}\ {\isasymAnd}\isabound{{\isasymDelta}}\ \isabound{y}\ \isabound{B}\ \isabound{A}{\isachardot}{\kern0pt}\ {\isasymlbrakk}\isaconst{wfcW}\ \isavar{W}\ \isabound{{\isasymDelta}}{\isacharsemicolon}{\kern0pt}\ {\isasymAnd}\isabound{{\isasymphi}}{\isachardot}{\kern0pt}\ \isavar{ent}\ \isavar{{\isasymGamma}}\ \isabound{{\isasymphi}}\ {\isasymLongrightarrow}\ \isavar{ent}\ \isabound{{\isasymDelta}}\ \isabound{{\isasymphi}}{\isacharsemicolon}{\kern0pt}\ \isavar{ent}\ \isabound{{\isasymDelta}}\ {\isacharparenleft}{\kern0pt}\isavar{sS}\ \isabound{y}{\isacharparenright}{\kern0pt}{\isacharsemicolon}{\kern0pt}\ \isavar{ent}\ \isabound{{\isasymDelta}}\ {\isacharparenleft}{\kern0pt}\isavar{sS}\ \isabound{B}{\isacharparenright}{\kern0pt}{\isacharsemicolon}{\kern0pt}\ \isavar{ent}\ \isabound{{\isasymDelta}}\ {\isacharparenleft}{\kern0pt}\isavar{sS}\ \isabound{A}{\isacharparenright}{\kern0pt}{\isasymrbrakk}\ {\isasymLongrightarrow}\ \isavar{ent}\ \isabound{{\isasymDelta}}\ {\isacharparenleft}{\kern0pt}\isaconst{gzms}\ {\isacharbrackleft}{\kern0pt}\isabound{y}{\isacharcomma}{\kern0pt}\ \isabound{B}{\isacharcomma}{\kern0pt}\ \isabound{A}{\isacharbrackright}{\kern0pt}\ {\isasymdownharpoonleft}\ {\isacharparenleft}{\kern0pt}\isactrlbold {\isasymnot}\isavar{sAll}\ {\isacharparenleft}{\kern0pt}\isactrlbold {\isasymlambda}{\isacharparenleft}{\kern0pt}\isactrlbold {\isasymnot}{\isacharparenleft}{\kern0pt}\isavar{sMem}\ \isactrlbold v\isactrlsub {\isadigit{0}}\ {\isacharparenleft}{\kern0pt}\isaconst{trmVar}\ {\isadigit{3}}{\isacharparenright}{\kern0pt}\ \isactrlbold {\isasymand}\ \isaconst{gzop{\isadigit{2}}}\ {\isadigit{0}}\ {\isadigit{1}}\ {\isadigit{4}}\ \isavar{{\isasympsi}}{\isacharparenright}{\kern0pt}{\isacharparenright}{\kern0pt}{\isacharparenright}{\kern0pt}{\isacharparenright}{\kern0pt}\ \isactrlbold B{\isacharparenright}{\kern0pt}{\isacharsemicolon}{\kern0pt}\ {\isasymAnd}\isabound{{\isasymDelta}}\ \isabound{u}\ \isabound{a}\ \isabound{b}{\isachardot}{\kern0pt}\ {\isasymlbrakk}\isaconst{wfcW}\ \isavar{W}\ \isabound{{\isasymDelta}}{\isacharsemicolon}{\kern0pt}\ {\isasymAnd}\isabound{{\isasymphi}}{\isachardot}{\kern0pt}\ \isavar{ent}\ \isavar{{\isasymGamma}}\ \isabound{{\isasymphi}}\ {\isasymLongrightarrow}\ \isavar{ent}\ \isabound{{\isasymDelta}}\ \isabound{{\isasymphi}}{\isacharsemicolon}{\kern0pt}\ \isavar{ent}\ \isabound{{\isasymDelta}}\ {\isacharparenleft}{\kern0pt}\isavar{sS}\ \isabound{u}{\isacharparenright}{\kern0pt}{\isacharsemicolon}{\kern0pt}\ \isavar{ent}\ \isabound{{\isasymDelta}}\ {\isacharparenleft}{\kern0pt}\isavar{sEq}\ \isabound{a}\ \isabound{b}{\isacharparenright}{\kern0pt}{\isacharsemicolon}{\kern0pt}\ \isavar{ent}\ \isabound{{\isasymDelta}}\ {\isacharparenleft}{\kern0pt}\isaconst{gzms}\ {\isacharbrackleft}{\kern0pt}\isabound{u}{\isacharcomma}{\kern0pt}\ \isabound{a}{\isacharbrackright}{\kern0pt}\ {\isasymdownharpoonleft}\ \isavar{{\isasympsi}}{\isacharparenright}{\kern0pt}{\isasymrbrakk}\ {\isasymLongrightarrow}\ \isavar{ent}\ \isabound{{\isasymDelta}}\ {\isacharparenleft}{\kern0pt}\isaconst{gzms}\ {\isacharbrackleft}{\kern0pt}\isabound{u}{\isacharcomma}{\kern0pt}\ \isabound{b}{\isacharbrackright}{\kern0pt}\ {\isasymdownharpoonleft}\ \isavar{{\isasympsi}}{\isacharparenright}{\kern0pt}{\isasymrbrakk}\ {\isasymLongrightarrow}\ \isavar{ent}\ \isavar{{\isasymGamma}}\ {\isacharparenleft}{\kern0pt}\isaconst{gset{\isacharunderscore}{\kern0pt}ops{\isachardot}{\kern0pt}gz{\isacharunderscore}{\kern0pt}rep{\isacharunderscore}{\kern0pt}tau}\ \isavar{sEq}\ \isavar{sMem}\ \isavar{sAll}\ \isavar{{\isasympsi}}{\isacharparenright}{\kern0pt}}%
}%
\SNIP{Hybrids-Paper-Statements:thm:gz-sep-gate-ext+1-0}{%
\isakeywordONE{thm}\isamarkupfalse%
\ gz{\isacharunderscore}{\kern0pt}sep{\isacharunderscore}{\kern0pt}gate{\isacharunderscore}{\kern0pt}ext%
\isanewline%
}%
\SNIP{Hybrids-Paper-Statements:thm:gz-sep-gate-ext+1-1}{%
\isa{{\isasymlbrakk}\isaconst{gzfW{\isacharunderscore}{\kern0pt}core}\ \isavar{sS}\ \isavar{sEq}\ \isavar{sMem}\ \isavar{sAll}\ \isavar{W}\ \isavar{HS}\ \isavar{ent}\ \isavar{sEmp}\ \isavar{sPair}\ \isavar{sUni}\ \isavar{sPow}\ \isavar{sSep}\ \isavar{sRep}\ \isavar{sCh}{\isacharsemicolon}{\kern0pt}\ \isaconst{wfcW}\ \isavar{W}\ \isavar{{\isasymDelta}}{\isacharsemicolon}{\kern0pt}\ \isavar{ent}\ \isavar{{\isasymDelta}}\ {\isacharparenleft}{\kern0pt}\isavar{sS}\ \isavar{A}{\isacharparenright}{\kern0pt}{\isacharsemicolon}{\kern0pt}\ \isavar{W}\ \isavar{{\isasympsi}}{\isacharsemicolon}{\kern0pt}\ {\isasymAnd}\isabound{{\isasymDelta}{\isacharprime}{\kern0pt}}\ \isabound{x}{\isachardot}{\kern0pt}\ {\isasymlbrakk}\isaconst{wfcW}\ \isavar{W}\ \isabound{{\isasymDelta}{\isacharprime}{\kern0pt}}{\isacharsemicolon}{\kern0pt}\ {\isasymAnd}\isabound{{\isasymphi}}{\isachardot}{\kern0pt}\ \isavar{ent}\ \isavar{{\isasymDelta}}\ \isabound{{\isasymphi}}\ {\isasymLongrightarrow}\ \isavar{ent}\ \isabound{{\isasymDelta}{\isacharprime}{\kern0pt}}\ \isabound{{\isasymphi}}{\isacharsemicolon}{\kern0pt}\ \isavar{ent}\ \isabound{{\isasymDelta}{\isacharprime}{\kern0pt}}\ {\isacharparenleft}{\kern0pt}\isavar{sS}\ \isabound{x}{\isacharparenright}{\kern0pt}{\isasymrbrakk}\ {\isasymLongrightarrow}\ \isavar{ent}\ \isabound{{\isasymDelta}{\isacharprime}{\kern0pt}}\ {\isacharparenleft}{\kern0pt}\isaconst{gzms}\ {\isacharbrackleft}{\kern0pt}\isabound{x}{\isacharbrackright}{\kern0pt}\ {\isasymdownharpoonleft}\ {\isacharparenleft}{\kern0pt}\isactrlbold {\isasymnot}\isavar{sAll}\ {\isacharparenleft}{\kern0pt}\isactrlbold {\isasymlambda}{\isacharparenleft}{\kern0pt}\isactrlbold {\isasymnot}\isaconst{gzsw}\ {\isasymdownharpoonleft}\ \isavar{{\isasympsi}}{\isacharparenright}{\kern0pt}{\isacharparenright}{\kern0pt}{\isacharparenright}{\kern0pt}\ \isactrlbold B{\isacharparenright}{\kern0pt}{\isasymrbrakk}\ {\isasymLongrightarrow}\ \isavar{ent}\ \isavar{{\isasymDelta}}\ {\isacharparenleft}{\kern0pt}\isaconst{gset{\isacharunderscore}{\kern0pt}ops{\isachardot}{\kern0pt}sBall}\ \isavar{sMem}\ \isavar{sAll}\ \isavar{A}\ {\isacharparenleft}{\kern0pt}\isactrlbold {\isasymlambda}{\isacharparenleft}{\kern0pt}{\isacharparenleft}{\kern0pt}{\isasymupharpoonleft}{\isacharparenleft}{\kern0pt}\isactrlbold {\isasymlambda}{\isacharparenleft}{\kern0pt}\isactrlbold {\isasymnot}\isavar{sAll}\ {\isacharparenleft}{\kern0pt}\isactrlbold {\isasymlambda}{\isacharparenleft}{\kern0pt}\isactrlbold {\isasymnot}\isaconst{gzsw}\ {\isasymdownharpoonleft}\ \isavar{{\isasympsi}}{\isacharparenright}{\kern0pt}{\isacharparenright}{\kern0pt}{\isacharparenright}{\kern0pt}{\isacharparenright}{\kern0pt}{\isacharparenright}{\kern0pt}\ \isactrlbold {\isasymcdot}\ \isactrlbold v\isactrlsub {\isadigit{0}}\ \isactrlbold B{\isacharparenright}{\kern0pt}{\isacharparenright}{\kern0pt}{\isacharparenright}{\kern0pt}}%
}%
\SNIP{Hybrids-Paper-Statements:thm:gz-allB+2-0}{%
\isakeywordONE{thm}\isamarkupfalse%
\ gz{\isacharunderscore}{\kern0pt}allB%
\isanewline%
}%
\SNIP{Hybrids-Paper-Statements:thm:gz-allB+2-1}{%
\isa{{\isasymlbrakk}\isaconst{gzfW{\isacharunderscore}{\kern0pt}core}\ \isavar{sS}\ \isavar{sEq}\ \isavar{sMem}\ \isavar{sAll}\ \isavar{W}\ \isavar{HS}\ \isavar{ent}\ \isavar{sEmp}\ \isavar{sPair}\ \isavar{sUni}\ \isavar{sPow}\ \isavar{sSep}\ \isavar{sRep}\ \isavar{sCh}{\isacharsemicolon}{\kern0pt}\ \isaconst{wfcW}\ \isavar{W}\ \isavar{{\isasymDelta}}{\isacharsemicolon}{\kern0pt}\ \isavar{W}\ \isavar{b}{\isacharsemicolon}{\kern0pt}\ {\isasymAnd}\isabound{{\isasymDelta}{\isacharprime}{\kern0pt}}\ \isabound{y}{\isachardot}{\kern0pt}\ {\isasymlbrakk}\isaconst{wfcW}\ \isavar{W}\ \isabound{{\isasymDelta}{\isacharprime}{\kern0pt}}{\isacharsemicolon}{\kern0pt}\ {\isasymAnd}\isabound{{\isasymphi}}{\isachardot}{\kern0pt}\ \isavar{ent}\ \isavar{{\isasymDelta}}\ \isabound{{\isasymphi}}\ {\isasymLongrightarrow}\ \isavar{ent}\ \isabound{{\isasymDelta}{\isacharprime}{\kern0pt}}\ \isabound{{\isasymphi}}{\isacharsemicolon}{\kern0pt}\ \isavar{ent}\ \isabound{{\isasymDelta}{\isacharprime}{\kern0pt}}\ {\isacharparenleft}{\kern0pt}\isavar{sS}\ \isabound{y}{\isacharparenright}{\kern0pt}{\isasymrbrakk}\ {\isasymLongrightarrow}\ \isavar{ent}\ \isabound{{\isasymDelta}{\isacharprime}{\kern0pt}}\ {\isacharparenleft}{\kern0pt}\isaconst{gzms}\ {\isacharbrackleft}{\kern0pt}\isabound{y}{\isacharbrackright}{\kern0pt}\ {\isasymdownharpoonleft}\ \isavar{b}\ \isactrlbold B{\isacharparenright}{\kern0pt}{\isasymrbrakk}\ {\isasymLongrightarrow}\ \isavar{ent}\ \isavar{{\isasymDelta}}\ {\isacharparenleft}{\kern0pt}\isavar{sAll}\ {\isacharparenleft}{\kern0pt}\isactrlbold {\isasymlambda}{\isacharparenleft}{\kern0pt}{\isacharparenleft}{\kern0pt}{\isasymupharpoonleft}{\isacharparenleft}{\kern0pt}\isactrlbold {\isasymlambda}\isavar{b}{\isacharparenright}{\kern0pt}{\isacharparenright}{\kern0pt}\ \isactrlbold {\isasymcdot}\ \isactrlbold v\isactrlsub {\isadigit{0}}\ \isactrlbold B{\isacharparenright}{\kern0pt}{\isacharparenright}{\kern0pt}{\isacharparenright}{\kern0pt}}%
}%
\SNIP{Hybrids-Paper-Statements:thm:gz-ballB+2-0}{%
\isakeywordONE{thm}\isamarkupfalse%
\ gz{\isacharunderscore}{\kern0pt}ballB%
\isanewline%
}%
\SNIP{Hybrids-Paper-Statements:thm:gz-ballB+2-1}{%
\isa{{\isasymlbrakk}\isaconst{gzfW{\isacharunderscore}{\kern0pt}core}\ \isavar{sS}\ \isavar{sEq}\ \isavar{sMem}\ \isavar{sAll}\ \isavar{W}\ \isavar{HS}\ \isavar{ent}\ \isavar{sEmp}\ \isavar{sPair}\ \isavar{sUni}\ \isavar{sPow}\ \isavar{sSep}\ \isavar{sRep}\ \isavar{sCh}{\isacharsemicolon}{\kern0pt}\ \isaconst{wfcW}\ \isavar{W}\ \isavar{{\isasymDelta}}{\isacharsemicolon}{\kern0pt}\ \isavar{ent}\ \isavar{{\isasymDelta}}\ {\isacharparenleft}{\kern0pt}\isavar{sS}\ \isavar{a}{\isacharparenright}{\kern0pt}{\isacharsemicolon}{\kern0pt}\ \isavar{W}\ \isavar{b}{\isacharsemicolon}{\kern0pt}\ {\isasymAnd}\isabound{{\isasymDelta}{\isacharprime}{\kern0pt}}\ \isabound{x}{\isachardot}{\kern0pt}\ {\isasymlbrakk}\isaconst{wfcW}\ \isavar{W}\ \isabound{{\isasymDelta}{\isacharprime}{\kern0pt}}{\isacharsemicolon}{\kern0pt}\ {\isasymAnd}\isabound{{\isasymphi}}{\isachardot}{\kern0pt}\ \isavar{ent}\ \isavar{{\isasymDelta}}\ \isabound{{\isasymphi}}\ {\isasymLongrightarrow}\ \isavar{ent}\ \isabound{{\isasymDelta}{\isacharprime}{\kern0pt}}\ \isabound{{\isasymphi}}{\isacharsemicolon}{\kern0pt}\ \isavar{ent}\ \isabound{{\isasymDelta}{\isacharprime}{\kern0pt}}\ {\isacharparenleft}{\kern0pt}\isavar{sS}\ \isabound{x}{\isacharparenright}{\kern0pt}{\isacharsemicolon}{\kern0pt}\ \isavar{ent}\ \isabound{{\isasymDelta}{\isacharprime}{\kern0pt}}\ {\isacharparenleft}{\kern0pt}\isavar{sMem}\ \isabound{x}\ \isavar{a}{\isacharparenright}{\kern0pt}{\isasymrbrakk}\ {\isasymLongrightarrow}\ \isavar{ent}\ \isabound{{\isasymDelta}{\isacharprime}{\kern0pt}}\ {\isacharparenleft}{\kern0pt}\isaconst{gzms}\ {\isacharbrackleft}{\kern0pt}\isabound{x}{\isacharbrackright}{\kern0pt}\ {\isasymdownharpoonleft}\ \isavar{b}\ \isactrlbold B{\isacharparenright}{\kern0pt}{\isasymrbrakk}\ {\isasymLongrightarrow}\ \isavar{ent}\ \isavar{{\isasymDelta}}\ {\isacharparenleft}{\kern0pt}\isaconst{gset{\isacharunderscore}{\kern0pt}ops{\isachardot}{\kern0pt}sBall}\ \isavar{sMem}\ \isavar{sAll}\ \isavar{a}\ {\isacharparenleft}{\kern0pt}\isactrlbold {\isasymlambda}{\isacharparenleft}{\kern0pt}{\isacharparenleft}{\kern0pt}{\isasymupharpoonleft}{\isacharparenleft}{\kern0pt}\isactrlbold {\isasymlambda}\isavar{b}{\isacharparenright}{\kern0pt}{\isacharparenright}{\kern0pt}\ \isactrlbold {\isasymcdot}\ \isactrlbold v\isactrlsub {\isadigit{0}}\ \isactrlbold B{\isacharparenright}{\kern0pt}{\isacharparenright}{\kern0pt}{\isacharparenright}{\kern0pt}}%
}%
\SNIP{Hybrids-Paper-Statements:thm:gz-rep-inst+2-0}{%
\isakeywordONE{thm}\isamarkupfalse%
\ gz{\isacharunderscore}{\kern0pt}rep{\isacharunderscore}{\kern0pt}inst%
\isanewline%
}%
\SNIP{Hybrids-Paper-Statements:thm:gz-rep-inst+2-1}{%
\isa{{\isasymlbrakk}\isaconst{gzfW{\isacharunderscore}{\kern0pt}core}\ \isavar{sS}\ \isavar{sEq}\ \isavar{sMem}\ \isavar{sAll}\ \isavar{W}\ \isavar{HS}\ \isavar{ent}\ \isavar{sEmp}\ \isavar{sPair}\ \isavar{sUni}\ \isavar{sPow}\ \isavar{sSep}\ \isavar{sRep}\ \isavar{sCh}{\isacharsemicolon}{\kern0pt}\ \isaconst{wfcW}\ \isavar{W}\ \isavar{{\isasymGamma}}{\isacharsemicolon}{\kern0pt}\ \isaconst{gset{\isacharunderscore}{\kern0pt}ops{\isachardot}{\kern0pt}pure{\isacharunderscore}{\kern0pt}fm}\ \isavar{sEq}\ \isavar{sMem}\ \isavar{sAll}\ {\isacharparenleft}{\kern0pt}\isaconst{Suc}\ {\isacharparenleft}{\kern0pt}\isaconst{Suc}\ \isavar{k}{\isacharparenright}{\kern0pt}{\isacharparenright}{\kern0pt}\ \isavar{{\isasympsi}}{\isacharsemicolon}{\kern0pt}\ {\isasymAnd}\isabound{i}{\isachardot}{\kern0pt}\ \isabound{i}\ {\isacharless}{\kern0pt}\ \isavar{k}\ {\isasymLongrightarrow}\ \isavar{sS}\ {\isacharparenleft}{\kern0pt}\isaconst{trmVar}\ \isabound{i}{\isacharparenright}{\kern0pt}\ {\isacharbar}{\kern0pt}{\isasymin}{\isacharbar}{\kern0pt}\ \isavar{{\isasymGamma}}{\isasymrbrakk}\ {\isasymLongrightarrow}\ \isavar{ent}\ \isavar{{\isasymGamma}}\ {\isacharparenleft}{\kern0pt}\isaconst{gset{\isacharunderscore}{\kern0pt}ops{\isachardot}{\kern0pt}gz{\isacharunderscore}{\kern0pt}rep{\isacharunderscore}{\kern0pt}tau}\ \isavar{sEq}\ \isavar{sMem}\ \isavar{sAll}\ \isavar{{\isasympsi}}{\isacharparenright}{\kern0pt}}%
}%
\SNIP{Hybrids-Paper-Statements:thm:gz-sepD+2-0}{%
\isakeywordONE{thm}\isamarkupfalse%
\ gz{\isacharunderscore}{\kern0pt}sepD%
\isanewline%
}%
\SNIP{Hybrids-Paper-Statements:thm:gz-sepD+2-1}{%
\isa{{\isasymlbrakk}\isaconst{gzfW{\isacharunderscore}{\kern0pt}core}\ \isavar{sS}\ \isavar{sEq}\ \isavar{sMem}\ \isavar{sAll}\ \isavar{W}\ \isavar{HS}\ \isavar{ent}\ \isavar{sEmp}\ \isavar{sPair}\ \isavar{sUni}\ \isavar{sPow}\ \isavar{sSep}\ \isavar{sRep}\ \isavar{sCh}{\isacharsemicolon}{\kern0pt}\ \isavar{ent}\ \isavar{{\isasymDelta}}\ {\isacharparenleft}{\kern0pt}\isavar{sS}\ \isavar{A}{\isacharparenright}{\kern0pt}{\isacharsemicolon}{\kern0pt}\ \isavar{ent}\ \isavar{{\isasymDelta}}\ {\isacharparenleft}{\kern0pt}\isaconst{gset{\isacharunderscore}{\kern0pt}ops{\isachardot}{\kern0pt}sBall}\ \isavar{sMem}\ \isavar{sAll}\ \isavar{A}\ {\isacharparenleft}{\kern0pt}\isactrlbold {\isasymlambda}{\isacharparenleft}{\kern0pt}{\isacharparenleft}{\kern0pt}{\isasymupharpoonleft}{\isacharparenleft}{\kern0pt}\isactrlbold {\isasymlambda}\isavar{b}{\isacharparenright}{\kern0pt}{\isacharparenright}{\kern0pt}\ \isactrlbold {\isasymcdot}\ \isactrlbold v\isactrlsub {\isadigit{0}}\ \isactrlbold B{\isacharparenright}{\kern0pt}{\isacharparenright}{\kern0pt}{\isacharparenright}{\kern0pt}{\isacharsemicolon}{\kern0pt}\ \isavar{ent}\ \isavar{{\isasymDelta}}\ {\isacharparenleft}{\kern0pt}\isavar{sMem}\ \isavar{x}\ {\isacharparenleft}{\kern0pt}\isavar{sSep}\ \isavar{A}\ {\isacharparenleft}{\kern0pt}\isactrlbold {\isasymlambda}\isavar{b}{\isacharparenright}{\kern0pt}{\isacharparenright}{\kern0pt}{\isacharparenright}{\kern0pt}{\isacharsemicolon}{\kern0pt}\ \isavar{ent}\ \isavar{{\isasymDelta}}\ {\isacharparenleft}{\kern0pt}\isavar{sS}\ \isavar{x}{\isacharparenright}{\kern0pt}{\isasymrbrakk}\ {\isasymLongrightarrow}\ \isavar{ent}\ \isavar{{\isasymDelta}}\ {\isacharparenleft}{\kern0pt}\isavar{sMem}\ \isavar{x}\ \isavar{A}{\isacharparenright}{\kern0pt}\isasep\isanewline%
}%
\SNIP{Hybrids-Paper-Statements:thm:gz-sepD+2-2}{%
{\isasymlbrakk}\isaconst{gzfW{\isacharunderscore}{\kern0pt}core}\ \isavar{sS}\ \isavar{sEq}\ \isavar{sMem}\ \isavar{sAll}\ \isavar{W}\ \isavar{HS}\ \isavar{ent}\ \isavar{sEmp}\ \isavar{sPair}\ \isavar{sUni}\ \isavar{sPow}\ \isavar{sSep}\ \isavar{sRep}\ \isavar{sCh}{\isacharsemicolon}{\kern0pt}\ \isavar{ent}\ \isavar{{\isasymDelta}}\ {\isacharparenleft}{\kern0pt}\isavar{sS}\ \isavar{A}{\isacharparenright}{\kern0pt}{\isacharsemicolon}{\kern0pt}\ \isavar{ent}\ \isavar{{\isasymDelta}}\ {\isacharparenleft}{\kern0pt}\isaconst{gset{\isacharunderscore}{\kern0pt}ops{\isachardot}{\kern0pt}sBall}\ \isavar{sMem}\ \isavar{sAll}\ \isavar{A}\ {\isacharparenleft}{\kern0pt}\isactrlbold {\isasymlambda}{\isacharparenleft}{\kern0pt}{\isacharparenleft}{\kern0pt}{\isasymupharpoonleft}{\isacharparenleft}{\kern0pt}\isactrlbold {\isasymlambda}\isavar{b}{\isacharparenright}{\kern0pt}{\isacharparenright}{\kern0pt}\ \isactrlbold {\isasymcdot}\ \isactrlbold v\isactrlsub {\isadigit{0}}\ \isactrlbold B{\isacharparenright}{\kern0pt}{\isacharparenright}{\kern0pt}{\isacharparenright}{\kern0pt}{\isacharsemicolon}{\kern0pt}\ \isavar{ent}\ \isavar{{\isasymDelta}}\ {\isacharparenleft}{\kern0pt}\isavar{sMem}\ \isavar{x}\ {\isacharparenleft}{\kern0pt}\isavar{sSep}\ \isavar{A}\ {\isacharparenleft}{\kern0pt}\isactrlbold {\isasymlambda}\isavar{b}{\isacharparenright}{\kern0pt}{\isacharparenright}{\kern0pt}{\isacharparenright}{\kern0pt}{\isacharsemicolon}{\kern0pt}\ \isavar{ent}\ \isavar{{\isasymDelta}}\ {\isacharparenleft}{\kern0pt}\isavar{sS}\ \isavar{x}{\isacharparenright}{\kern0pt}{\isasymrbrakk}\ {\isasymLongrightarrow}\ \isavar{ent}\ \isavar{{\isasymDelta}}\ {\isacharparenleft}{\kern0pt}\isaconst{gzms}\ {\isacharbrackleft}{\kern0pt}\isavar{x}{\isacharbrackright}{\kern0pt}\ {\isasymdownharpoonleft}\ \isavar{b}{\isacharparenright}{\kern0pt}}%
}%
\SNIP{Hybrids-Paper-Statements:thm:gz-sepI+2-0}{%
\isakeywordONE{thm}\isamarkupfalse%
\ gz{\isacharunderscore}{\kern0pt}sepI%
\isanewline%
}%
\SNIP{Hybrids-Paper-Statements:thm:gz-sepI+2-1}{%
\isa{{\isasymlbrakk}\isaconst{gzfW{\isacharunderscore}{\kern0pt}core}\ \isavar{sS}\ \isavar{sEq}\ \isavar{sMem}\ \isavar{sAll}\ \isavar{W}\ \isavar{HS}\ \isavar{ent}\ \isavar{sEmp}\ \isavar{sPair}\ \isavar{sUni}\ \isavar{sPow}\ \isavar{sSep}\ \isavar{sRep}\ \isavar{sCh}{\isacharsemicolon}{\kern0pt}\ \isavar{ent}\ \isavar{{\isasymDelta}}\ {\isacharparenleft}{\kern0pt}\isavar{sS}\ \isavar{A}{\isacharparenright}{\kern0pt}{\isacharsemicolon}{\kern0pt}\ \isavar{ent}\ \isavar{{\isasymDelta}}\ {\isacharparenleft}{\kern0pt}\isaconst{gset{\isacharunderscore}{\kern0pt}ops{\isachardot}{\kern0pt}sBall}\ \isavar{sMem}\ \isavar{sAll}\ \isavar{A}\ {\isacharparenleft}{\kern0pt}\isactrlbold {\isasymlambda}{\isacharparenleft}{\kern0pt}{\isacharparenleft}{\kern0pt}{\isasymupharpoonleft}{\isacharparenleft}{\kern0pt}\isactrlbold {\isasymlambda}\isavar{b}{\isacharparenright}{\kern0pt}{\isacharparenright}{\kern0pt}\ \isactrlbold {\isasymcdot}\ \isactrlbold v\isactrlsub {\isadigit{0}}\ \isactrlbold B{\isacharparenright}{\kern0pt}{\isacharparenright}{\kern0pt}{\isacharparenright}{\kern0pt}{\isacharsemicolon}{\kern0pt}\ \isavar{ent}\ \isavar{{\isasymDelta}}\ {\isacharparenleft}{\kern0pt}\isavar{sMem}\ \isavar{x}\ \isavar{A}{\isacharparenright}{\kern0pt}{\isacharsemicolon}{\kern0pt}\ \isavar{ent}\ \isavar{{\isasymDelta}}\ {\isacharparenleft}{\kern0pt}\isaconst{gzms}\ {\isacharbrackleft}{\kern0pt}\isavar{x}{\isacharbrackright}{\kern0pt}\ {\isasymdownharpoonleft}\ \isavar{b}{\isacharparenright}{\kern0pt}{\isacharsemicolon}{\kern0pt}\ \isavar{ent}\ \isavar{{\isasymDelta}}\ {\isacharparenleft}{\kern0pt}\isavar{sS}\ \isavar{x}{\isacharparenright}{\kern0pt}{\isasymrbrakk}\ {\isasymLongrightarrow}\ \isavar{ent}\ \isavar{{\isasymDelta}}\ {\isacharparenleft}{\kern0pt}\isavar{sMem}\ \isavar{x}\ {\isacharparenleft}{\kern0pt}\isavar{sSep}\ \isavar{A}\ {\isacharparenleft}{\kern0pt}\isactrlbold {\isasymlambda}\isavar{b}{\isacharparenright}{\kern0pt}{\isacharparenright}{\kern0pt}{\isacharparenright}{\kern0pt}}%
}%
\SNIP{Hybrids-Paper-Statements:context:gzaW-sep+1-0}{%
\isakeywordONE{context}\isamarkupfalse%
\ gzaW{\isacharunderscore}{\kern0pt}sep%
}%
\SNIP{Hybrids-Paper-Statements:thm:gz-ax-sep+1-0}{%
\isakeywordONE{thm}\isamarkupfalse%
\ gz{\isacharunderscore}{\kern0pt}ax{\isacharunderscore}{\kern0pt}sep%
\isanewline%
}%
\SNIP{Hybrids-Paper-Statements:thm:gz-ax-sep+1-1}{%
\isa{{\isasymlbrakk}\isaconst{gzaW{\isacharunderscore}{\kern0pt}sep}\ \isavar{sS}\ \isavar{sEq}\ \isavar{sMem}\ \isavar{sAll}\ \isavar{W}\ \isavar{HS}\ \isavar{ent}\ \isavar{sEmp}\ \isavar{sSep}{\isacharsemicolon}{\kern0pt}\ \isaconst{zf{\isacharunderscore}{\kern0pt}syntax{\isachardot}{\kern0pt}zz{\isacharunderscore}{\kern0pt}zwf}\ {\isasymlbrace}\isaconst{roNot}{\isasymrbrace}\ {\isasymlbrace}\isaconst{roOr}{\isasymrbrace}\ {\isasymlbrace}\isaconst{roEq}{\isasymrbrace}\ {\isadigit{1}}{\isadigit{0}}\ {\isadigit{1}}{\isadigit{1}}\ {\isacharparenleft}{\kern0pt}\isaconst{zf{\isacharunderscore}{\kern0pt}syntax{\isachardot}{\kern0pt}zf{\isacharunderscore}{\kern0pt}sep}\ {\isasymlbrace}\isaconst{roNot}{\isasymrbrace}\ {\isasymlbrace}\isaconst{roOr}{\isasymrbrace}\ {\isadigit{1}}{\isadigit{0}}\ {\isadigit{1}}{\isadigit{1}}\ \isavar{{\isasymphi}}{\isacharparenright}{\kern0pt}{\isasymrbrakk}\ {\isasymLongrightarrow}\ \isaconst{gsetW{\isachardot}{\kern0pt}gz{\isacharunderscore}{\kern0pt}J}\ \isavar{sS}\ \isavar{sEq}\ \isavar{sMem}\ \isavar{sAll}\ \isavar{ent}\ \isavar{{\isasymGamma}}\ {\isacharparenleft}{\kern0pt}\isaconst{zf{\isacharunderscore}{\kern0pt}syntax{\isachardot}{\kern0pt}zf{\isacharunderscore}{\kern0pt}sep}\ {\isasymlbrace}\isaconst{roNot}{\isasymrbrace}\ {\isasymlbrace}\isaconst{roOr}{\isasymrbrace}\ {\isadigit{1}}{\isadigit{0}}\ {\isadigit{1}}{\isadigit{1}}\ \isavar{{\isasymphi}}{\isacharparenright}{\kern0pt}}%
}%
\SNIP{Hybrids-Paper-Statements:context:gzaW-union+1-0}{%
\isakeywordONE{context}\isamarkupfalse%
\ gzaW{\isacharunderscore}{\kern0pt}union%
}%
\SNIP{Hybrids-Paper-Statements:thm:gz-ax-union+1-0}{%
\isakeywordONE{thm}\isamarkupfalse%
\ gz{\isacharunderscore}{\kern0pt}ax{\isacharunderscore}{\kern0pt}union%
\isanewline%
}%
\SNIP{Hybrids-Paper-Statements:thm:gz-ax-union+1-1}{%
\isa{\isaconst{gzaW{\isacharunderscore}{\kern0pt}union}\ \isavar{sS}\ \isavar{sEq}\ \isavar{sMem}\ \isavar{sAll}\ \isavar{W}\ \isavar{HS}\ \isavar{ent}\ \isavar{sEmp}\ \isavar{sUni}\ {\isasymLongrightarrow}\ \isaconst{gsetW{\isachardot}{\kern0pt}gz{\isacharunderscore}{\kern0pt}J}\ \isavar{sS}\ \isavar{sEq}\ \isavar{sMem}\ \isavar{sAll}\ \isavar{ent}\ \isavar{{\isasymGamma}}\ {\isacharparenleft}{\kern0pt}\isaconst{zf{\isacharunderscore}{\kern0pt}syntax{\isachardot}{\kern0pt}zf{\isacharunderscore}{\kern0pt}union}\ {\isasymlbrace}\isaconst{roNot}{\isasymrbrace}\ {\isasymlbrace}\isaconst{roOr}{\isasymrbrace}\ {\isadigit{1}}{\isadigit{0}}\ {\isadigit{1}}{\isadigit{1}}{\isacharparenright}{\kern0pt}}%
}%
\SNIP{Hybrids-Paper-Statements:thm:gz-union-inst+1-0}{%
\isakeywordONE{thm}\isamarkupfalse%
\ gz{\isacharunderscore}{\kern0pt}union{\isacharunderscore}{\kern0pt}inst%
\isanewline%
}%
\SNIP{Hybrids-Paper-Statements:thm:gz-union-inst+1-1}{%
\isa{{\isasymlbrakk}\isaconst{gzaW{\isacharunderscore}{\kern0pt}union}\ \isavar{sS}\ \isavar{sEq}\ \isavar{sMem}\ \isavar{sAll}\ \isavar{W}\ \isavar{HS}\ \isavar{ent}\ \isavar{sEmp}\ \isavar{sUni}{\isacharsemicolon}{\kern0pt}\ \isaconst{wfcW}\ \isavar{W}\ \isavar{{\isasymDelta}}{\isasymrbrakk}\ {\isasymLongrightarrow}\ \isavar{ent}\ \isavar{{\isasymDelta}}\ {\isacharparenleft}{\kern0pt}\isaconst{gset{\isacharunderscore}{\kern0pt}ops{\isachardot}{\kern0pt}gz{\isacharunderscore}{\kern0pt}tr}\ \isavar{sEq}\ \isavar{sMem}\ \isavar{sAll}\ {\isacharparenleft}{\kern0pt}\isaconst{zf{\isacharunderscore}{\kern0pt}syntax{\isachardot}{\kern0pt}zf{\isacharunderscore}{\kern0pt}union}\ {\isasymlbrace}\isaconst{roNot}{\isasymrbrace}\ {\isasymlbrace}\isaconst{roOr}{\isasymrbrace}\ {\isadigit{1}}{\isadigit{0}}\ {\isadigit{1}}{\isadigit{1}}{\isacharparenright}{\kern0pt}{\isacharparenright}{\kern0pt}}%
}%
\SNIP{Hybrids-Paper-Statements:context:gzfW+1-0}{%
\isakeywordONE{context}\isamarkupfalse%
\ gzfW%
}%
\SNIP{Hybrids-Paper-Statements:thm:gz-case-ax+1-0}{%
\isakeywordONE{thm}\isamarkupfalse%
\ gz{\isacharunderscore}{\kern0pt}case{\isacharunderscore}{\kern0pt}ax%
\isanewline%
}%
\SNIP{Hybrids-Paper-Statements:thm:gz-case-ax+1-1}{%
\isa{{\isasymlbrakk}\isaconst{gzfW}\ \isavar{sS}\ \isavar{sEq}\ \isavar{sMem}\ \isavar{sAll}\ \isavar{W}\ \isavar{HS}\ \isavar{ent}\ \isavar{sEmp}\ \isavar{sPair}\ \isavar{sUni}\ \isavar{sPow}\ \isavar{sSep}\ \isavar{sRep}\ \isavar{sCh}\ \isavar{sOmg}{\isacharsemicolon}{\kern0pt}\ \isaconst{zf{\isacharunderscore}{\kern0pt}syntax{\isachardot}{\kern0pt}zf{\isacharunderscore}{\kern0pt}axiom}\ {\isasymlbrace}\isaconst{roNot}{\isasymrbrace}\ {\isasymlbrace}\isaconst{roOr}{\isasymrbrace}\ {\isasymlbrace}\isaconst{roEq}{\isasymrbrace}\ {\isadigit{1}}{\isadigit{0}}\ {\isadigit{1}}{\isadigit{1}}\ \isavar{b}\ \isavar{a}{\isacharsemicolon}{\kern0pt}\ \isaconst{zf{\isacharunderscore}{\kern0pt}syntax{\isachardot}{\kern0pt}zz{\isacharunderscore}{\kern0pt}zwf}\ {\isasymlbrace}\isaconst{roNot}{\isasymrbrace}\ {\isasymlbrace}\isaconst{roOr}{\isasymrbrace}\ {\isasymlbrace}\isaconst{roEq}{\isasymrbrace}\ {\isadigit{1}}{\isadigit{0}}\ {\isadigit{1}}{\isadigit{1}}\ \isavar{a}{\isasymrbrakk}\ {\isasymLongrightarrow}\ \isaconst{gsetW{\isachardot}{\kern0pt}gz{\isacharunderscore}{\kern0pt}J}\ \isavar{sS}\ \isavar{sEq}\ \isavar{sMem}\ \isavar{sAll}\ \isavar{ent}\ \isavar{{\isasymGamma}}\ \isavar{a}}%
}%
\SNIP{Hybrids-Paper-Statements:thm:gz-zf-consistency-transfer+1-0}{%
\isakeywordONE{thm}\isamarkupfalse%
\ gz{\isacharunderscore}{\kern0pt}zf{\isacharunderscore}{\kern0pt}consistency{\isacharunderscore}{\kern0pt}transfer%
\isanewline%
}%
\SNIP{Hybrids-Paper-Statements:thm:gz-zf-consistency-transfer+1-1}{%
\isa{{\isasymlbrakk}\isaconst{gzfW}\ \isavar{sS}\ \isavar{sEq}\ \isavar{sMem}\ \isavar{sAll}\ \isavar{W}\ \isavar{HS}\ \isavar{ent}\ \isavar{sEmp}\ \isavar{sPair}\ \isavar{sUni}\ \isavar{sPow}\ \isavar{sSep}\ \isavar{sRep}\ \isavar{sCh}\ \isavar{sOmg}{\isacharsemicolon}{\kern0pt}\ \isaconst{prf{\isacharunderscore}{\kern0pt}derives{\isachardot}{\kern0pt}valid}\ {\isacharparenleft}{\kern0pt}\isaconst{zf{\isacharunderscore}{\kern0pt}syntax{\isachardot}{\kern0pt}derives}\ {\isasymlbrace}\isaconst{roNot}{\isasymrbrace}\ {\isasymlbrace}\isaconst{roOr}{\isasymrbrace}\ {\isasymlbrace}\isaconst{roEq}{\isasymrbrace}\ {\isadigit{1}}{\isadigit{0}}\ {\isadigit{1}}{\isadigit{1}}\ \isavar{wac}{\isacharparenright}{\kern0pt}\ \isavar{P}{\isacharsemicolon}{\kern0pt}\ \isaconst{zf{\isacharunderscore}{\kern0pt}syntax{\isachardot}{\kern0pt}zz{\isacharunderscore}{\kern0pt}zwf{\isacharunderscore}{\kern0pt}prf}\ {\isasymlbrace}\isaconst{roNot}{\isasymrbrace}\ {\isasymlbrace}\isaconst{roOr}{\isasymrbrace}\ {\isasymlbrace}\isaconst{roEq}{\isasymrbrace}\ {\isadigit{1}}{\isadigit{0}}\ {\isadigit{1}}{\isadigit{1}}\ \isavar{P}{\isacharsemicolon}{\kern0pt}\ \isavar{P}\ {\isasymC}{\isasymlbrakk}{\isacharbraceleft}{\kern0pt}{\isacharbar}{\kern0pt}{\isacharbar}{\kern0pt}{\isacharbraceright}{\kern0pt}\ {\isasymturnstile}\ \isactrlbold {\isasymnot}\isactrlbold v\isactrlsub {\isadigit{0}}\ \isactrlbold {\isacharequal}{\kern0pt}\ \isactrlbold v\isactrlsub {\isadigit{0}}{\isasymrbrakk}{\isasymrbrakk}\ {\isasymLongrightarrow}\ \isavar{ent}\ {\isacharbraceleft}{\kern0pt}{\isacharbar}{\kern0pt}{\isacharbar}{\kern0pt}{\isacharbraceright}{\kern0pt}\ {\isacharparenleft}{\kern0pt}\isactrlbold {\isadigit{0}}\ \isactrlbold {\isacharequal}{\kern0pt}\ \isactrlbold {\isadigit{1}}{\isacharparenright}{\kern0pt}}%
}%
\SNIP{Hybrids-Paper-Statements:thm:gz-zf-embed-closed+1-0}{%
\isakeywordONE{thm}\isamarkupfalse%
\ gz{\isacharunderscore}{\kern0pt}zf{\isacharunderscore}{\kern0pt}embed{\isacharunderscore}{\kern0pt}closed%
\isanewline%
}%
\SNIP{Hybrids-Paper-Statements:thm:gz-zf-embed-closed+1-1}{%
\isa{{\isasymlbrakk}\isaconst{gzfW}\ \isavar{sS}\ \isavar{sEq}\ \isavar{sMem}\ \isavar{sAll}\ \isavar{W}\ \isavar{HS}\ \isavar{ent}\ \isavar{sEmp}\ \isavar{sPair}\ \isavar{sUni}\ \isavar{sPow}\ \isavar{sSep}\ \isavar{sRep}\ \isavar{sCh}\ \isavar{sOmg}{\isacharsemicolon}{\kern0pt}\ \isaconst{prf{\isacharunderscore}{\kern0pt}derives{\isachardot}{\kern0pt}valid}\ {\isacharparenleft}{\kern0pt}\isaconst{zf{\isacharunderscore}{\kern0pt}syntax{\isachardot}{\kern0pt}derives}\ {\isasymlbrace}\isaconst{roNot}{\isasymrbrace}\ {\isasymlbrace}\isaconst{roOr}{\isasymrbrace}\ {\isasymlbrace}\isaconst{roEq}{\isasymrbrace}\ {\isadigit{1}}{\isadigit{0}}\ {\isadigit{1}}{\isadigit{1}}\ \isavar{wac}{\isacharparenright}{\kern0pt}\ \isavar{P}{\isacharsemicolon}{\kern0pt}\ \isaconst{zf{\isacharunderscore}{\kern0pt}syntax{\isachardot}{\kern0pt}zz{\isacharunderscore}{\kern0pt}zwf{\isacharunderscore}{\kern0pt}prf}\ {\isasymlbrace}\isaconst{roNot}{\isasymrbrace}\ {\isasymlbrace}\isaconst{roOr}{\isasymrbrace}\ {\isasymlbrace}\isaconst{roEq}{\isasymrbrace}\ {\isadigit{1}}{\isadigit{0}}\ {\isadigit{1}}{\isadigit{1}}\ \isavar{P}{\isacharsemicolon}{\kern0pt}\ \isavar{P}\ {\isasymC}{\isasymlbrakk}{\isacharbraceleft}{\kern0pt}{\isacharbar}{\kern0pt}{\isacharbar}{\kern0pt}{\isacharbraceright}{\kern0pt}\ {\isasymturnstile}\ \isavar{c}{\isasymrbrakk}{\isacharsemicolon}{\kern0pt}\ {\isasymAnd}\isabound{i}{\isachardot}{\kern0pt}\ {\isasymnot}\ \isaconst{free}\ \isabound{i}\ \isavar{c}{\isasymrbrakk}\ {\isasymLongrightarrow}\ \isavar{ent}\ {\isacharbraceleft}{\kern0pt}{\isacharbar}{\kern0pt}{\isacharbar}{\kern0pt}{\isacharbraceright}{\kern0pt}\ {\isacharparenleft}{\kern0pt}\isaconst{gset{\isacharunderscore}{\kern0pt}ops{\isachardot}{\kern0pt}gz{\isacharunderscore}{\kern0pt}tr}\ \isavar{sEq}\ \isavar{sMem}\ \isavar{sAll}\ \isavar{c}{\isacharparenright}{\kern0pt}}%
}%
\SNIP{Hybrids-Paper-Statements:thm:gz-zf-embed+1-0}{%
\isakeywordONE{thm}\isamarkupfalse%
\ gz{\isacharunderscore}{\kern0pt}zf{\isacharunderscore}{\kern0pt}embed%
\isanewline%
}%
\SNIP{Hybrids-Paper-Statements:thm:gz-zf-embed+1-1}{%
\isa{{\isasymlbrakk}\isaconst{gzfW}\ \isavar{sS}\ \isavar{sEq}\ \isavar{sMem}\ \isavar{sAll}\ \isavar{W}\ \isavar{HS}\ \isavar{ent}\ \isavar{sEmp}\ \isavar{sPair}\ \isavar{sUni}\ \isavar{sPow}\ \isavar{sSep}\ \isavar{sRep}\ \isavar{sCh}\ \isavar{sOmg}{\isacharsemicolon}{\kern0pt}\ \isaconst{prf{\isacharunderscore}{\kern0pt}derives{\isachardot}{\kern0pt}valid}\ {\isacharparenleft}{\kern0pt}\isaconst{zf{\isacharunderscore}{\kern0pt}syntax{\isachardot}{\kern0pt}derives}\ {\isasymlbrace}\isaconst{roNot}{\isasymrbrace}\ {\isasymlbrace}\isaconst{roOr}{\isasymrbrace}\ {\isasymlbrace}\isaconst{roEq}{\isasymrbrace}\ {\isadigit{1}}{\isadigit{0}}\ {\isadigit{1}}{\isadigit{1}}\ \isavar{wac}{\isacharparenright}{\kern0pt}\ \isavar{P}{\isacharsemicolon}{\kern0pt}\ \isaconst{zf{\isacharunderscore}{\kern0pt}syntax{\isachardot}{\kern0pt}zz{\isacharunderscore}{\kern0pt}zwf{\isacharunderscore}{\kern0pt}prf}\ {\isasymlbrace}\isaconst{roNot}{\isasymrbrace}\ {\isasymlbrace}\isaconst{roOr}{\isasymrbrace}\ {\isasymlbrace}\isaconst{roEq}{\isasymrbrace}\ {\isadigit{1}}{\isadigit{0}}\ {\isadigit{1}}{\isadigit{1}}\ \isavar{P}{\isacharsemicolon}{\kern0pt}\ \isavar{P}\ {\isasymC}{\isasymlbrakk}\isavar{{\isasymGamma}}\ {\isasymturnstile}\ \isavar{c}{\isasymrbrakk}{\isasymrbrakk}\ {\isasymLongrightarrow}\ \isaconst{gsetW{\isachardot}{\kern0pt}gz{\isacharunderscore}{\kern0pt}J}\ \isavar{sS}\ \isavar{sEq}\ \isavar{sMem}\ \isavar{sAll}\ \isavar{ent}\ \isavar{{\isasymGamma}}\ \isavar{c}}%
}%
\SNIP{Hybrids-Paper-Statements:thm:gz-zf-embed-unf+1-0}{%
\isakeywordONE{thm}\isamarkupfalse%
\ gz{\isacharunderscore}{\kern0pt}zf{\isacharunderscore}{\kern0pt}embed{\isacharunderscore}{\kern0pt}unf%
\isanewline%
}%
\SNIP{Hybrids-Paper-Statements:thm:gz-zf-embed-unf+1-1}{%
\isa{{\isasymlbrakk}\isaconst{gzfW}\ \isavar{sS}\ \isavar{sEq}\ \isavar{sMem}\ \isavar{sAll}\ \isavar{W}\ \isavar{HS}\ \isavar{ent}\ \isavar{sEmp}\ \isavar{sPair}\ \isavar{sUni}\ \isavar{sPow}\ \isavar{sSep}\ \isavar{sRep}\ \isavar{sCh}\ \isavar{sOmg}{\isacharsemicolon}{\kern0pt}\ \isaconst{prf{\isacharunderscore}{\kern0pt}derives{\isachardot}{\kern0pt}valid}\ {\isacharparenleft}{\kern0pt}\isaconst{zf{\isacharunderscore}{\kern0pt}syntax{\isachardot}{\kern0pt}derives}\ {\isasymlbrace}\isaconst{roNot}{\isasymrbrace}\ {\isasymlbrace}\isaconst{roOr}{\isasymrbrace}\ {\isasymlbrace}\isaconst{roEq}{\isasymrbrace}\ {\isadigit{1}}{\isadigit{0}}\ {\isadigit{1}}{\isadigit{1}}\ \isavar{wac}{\isacharparenright}{\kern0pt}\ \isavar{P}{\isacharsemicolon}{\kern0pt}\ \isaconst{zf{\isacharunderscore}{\kern0pt}syntax{\isachardot}{\kern0pt}zz{\isacharunderscore}{\kern0pt}zwf{\isacharunderscore}{\kern0pt}prf}\ {\isasymlbrace}\isaconst{roNot}{\isasymrbrace}\ {\isasymlbrace}\isaconst{roOr}{\isasymrbrace}\ {\isasymlbrace}\isaconst{roEq}{\isasymrbrace}\ {\isadigit{1}}{\isadigit{0}}\ {\isadigit{1}}{\isadigit{1}}\ \isavar{P}{\isacharsemicolon}{\kern0pt}\ \isavar{P}\ {\isasymC}{\isasymlbrakk}\isavar{{\isasymGamma}}\ {\isasymturnstile}\ \isavar{c}{\isasymrbrakk}{\isacharsemicolon}{\kern0pt}\ {\isasymAnd}\isabound{i}{\isachardot}{\kern0pt}\ \isaconst{free}\ \isabound{i}\ \isavar{{\isasymGamma}}\ {\isasymLongrightarrow}\ \isabound{i}\ {\isacharbar}{\kern0pt}{\isasymin}{\isacharbar}{\kern0pt}\ \isavar{X}{\isacharsemicolon}{\kern0pt}\ {\isasymAnd}\isabound{i}{\isachardot}{\kern0pt}\ \isaconst{free}\ \isabound{i}\ \isavar{c}\ {\isasymLongrightarrow}\ \isabound{i}\ {\isacharbar}{\kern0pt}{\isasymin}{\isacharbar}{\kern0pt}\ \isavar{X}{\isasymrbrakk}\ {\isasymLongrightarrow}\ \isavar{ent}\ {\isacharparenleft}{\kern0pt}\isaconst{gset{\isacharunderscore}{\kern0pt}sigW{\isachardot}{\kern0pt}gzTh}\ \isavar{sS}\ \isavar{X}\ {\isacharbar}{\kern0pt}{\isasymunion}{\isacharbar}{\kern0pt}\ \isaconst{gset{\isacharunderscore}{\kern0pt}ops{\isachardot}{\kern0pt}gz{\isacharunderscore}{\kern0pt}tr}\ \isavar{sEq}\ \isavar{sMem}\ \isavar{sAll}\ {\isacharbar}{\kern0pt}{\isacharbackquote}{\kern0pt}{\isacharbar}{\kern0pt}\ \isavar{{\isasymGamma}}{\isacharparenright}{\kern0pt}\ {\isacharparenleft}{\kern0pt}\isaconst{gset{\isacharunderscore}{\kern0pt}ops{\isachardot}{\kern0pt}gz{\isacharunderscore}{\kern0pt}tr}\ \isavar{sEq}\ \isavar{sMem}\ \isavar{sAll}\ \isavar{c}{\isacharparenright}{\kern0pt}}%
}%
\SNIP{Hybrids-Paper-Statements:thm:gzfW-D-sati+1-0}{%
\isakeywordONE{thm}\isamarkupfalse%
\ gzfW{\isacharunderscore}{\kern0pt}D{\isacharunderscore}{\kern0pt}sati%
\isanewline%
}%
\SNIP{Hybrids-Paper-Statements:thm:gzfW-D-sati+1-1}{%
\isa{\isaconst{gzfW}\ \isavar{sS}\ \isavar{sEq}\ \isavar{sMem}\ \isavar{sAll}\ \isavar{W}\ \isavar{HS}\ \isavar{ent}\ \isavar{sEmp}\ \isavar{sPair}\ \isavar{sUni}\ \isavar{sPow}\ \isavar{sSep}\ \isavar{sRep}\ \isavar{sCh}\ \isavar{sOmg}\ {\isasymLongrightarrow}\ \isaconst{gzfW{\isacharunderscore}{\kern0pt}D}\ \isavar{sS}\ \isavar{sEq}\ \isavar{sMem}\ \isavar{sAll}\ \isavar{W}\ \isavar{HS}\ \isavar{ent}\ \isavar{sEmp}\ \isavar{sPair}\ \isavar{sUni}\ \isavar{sPow}\ \isavar{sSep}\ \isavar{sRep}\ \isavar{sCh}\ \isavar{sOmg}\ {\isacharparenleft}{\kern0pt}{\isasymlambda}{\isacharunderscore}{\kern0pt}{\isachardot}{\kern0pt}\ \isaconst{True}{\isacharparenright}{\kern0pt}}%
}%
\SNIP{Hybrids-Paper-Statements:context:gzfW-fin+1-0}{%
\isakeywordONE{context}\isamarkupfalse%
\ gzfW{\isacharunderscore}{\kern0pt}fin%
}%
\SNIP{Hybrids-Paper-Statements:thm:gz-case-ax-fin+1-0}{%
\isakeywordONE{thm}\isamarkupfalse%
\ gz{\isacharunderscore}{\kern0pt}case{\isacharunderscore}{\kern0pt}ax{\isacharunderscore}{\kern0pt}fin%
\isanewline%
}%
\SNIP{Hybrids-Paper-Statements:thm:gz-case-ax-fin+1-1}{%
\isa{{\isasymlbrakk}\isaconst{gzfW{\isacharunderscore}{\kern0pt}fin}\ \isavar{sS}\ \isavar{sEq}\ \isavar{sMem}\ \isavar{sAll}\ \isavar{W}\ \isavar{HS}\ \isavar{ent}\ \isavar{sEmp}\ \isavar{sPair}\ \isavar{sUni}\ \isavar{sPow}\ \isavar{sSep}\ \isavar{sRep}\ \isavar{sCh}{\isacharsemicolon}{\kern0pt}\ \isaconst{zf{\isacharunderscore}{\kern0pt}syntax{\isachardot}{\kern0pt}zf{\isacharunderscore}{\kern0pt}axiom}\ {\isasymlbrace}\isaconst{roNot}{\isasymrbrace}\ {\isasymlbrace}\isaconst{roOr}{\isasymrbrace}\ {\isasymlbrace}\isaconst{roEq}{\isasymrbrace}\ {\isadigit{1}}{\isadigit{0}}\ {\isadigit{1}}{\isadigit{1}}\ \isavar{b}\ \isavar{a}{\isacharsemicolon}{\kern0pt}\ \isavar{a}\ {\isasymnoteq}\ \isaconst{zf{\isacharunderscore}{\kern0pt}syntax{\isachardot}{\kern0pt}zf{\isacharunderscore}{\kern0pt}inf}\ {\isasymlbrace}\isaconst{roNot}{\isasymrbrace}\ {\isasymlbrace}\isaconst{roOr}{\isasymrbrace}\ {\isasymlbrace}\isaconst{roEq}{\isasymrbrace}\ {\isadigit{1}}{\isadigit{0}}\ {\isadigit{1}}{\isadigit{1}}{\isacharsemicolon}{\kern0pt}\ \isaconst{zf{\isacharunderscore}{\kern0pt}syntax{\isachardot}{\kern0pt}zz{\isacharunderscore}{\kern0pt}zwf}\ {\isasymlbrace}\isaconst{roNot}{\isasymrbrace}\ {\isasymlbrace}\isaconst{roOr}{\isasymrbrace}\ {\isasymlbrace}\isaconst{roEq}{\isasymrbrace}\ {\isadigit{1}}{\isadigit{0}}\ {\isadigit{1}}{\isadigit{1}}\ \isavar{a}{\isasymrbrakk}\ {\isasymLongrightarrow}\ \isaconst{gsetW{\isachardot}{\kern0pt}gz{\isacharunderscore}{\kern0pt}J}\ \isavar{sS}\ \isavar{sEq}\ \isavar{sMem}\ \isavar{sAll}\ \isavar{ent}\ \isavar{{\isasymGamma}}\ \isavar{a}}%
}%
\SNIP{Hybrids-Paper-Statements:thm:gz-zf-consistency-transfer-fin+1-0}{%
\isakeywordONE{thm}\isamarkupfalse%
\ gz{\isacharunderscore}{\kern0pt}zf{\isacharunderscore}{\kern0pt}consistency{\isacharunderscore}{\kern0pt}transfer{\isacharunderscore}{\kern0pt}fin%
\isanewline%
}%
\SNIP{Hybrids-Paper-Statements:thm:gz-zf-consistency-transfer-fin+1-1}{%
\isa{{\isasymlbrakk}\isaconst{gzfW{\isacharunderscore}{\kern0pt}fin}\ \isavar{sS}\ \isavar{sEq}\ \isavar{sMem}\ \isavar{sAll}\ \isavar{W}\ \isavar{HS}\ \isavar{ent}\ \isavar{sEmp}\ \isavar{sPair}\ \isavar{sUni}\ \isavar{sPow}\ \isavar{sSep}\ \isavar{sRep}\ \isavar{sCh}{\isacharsemicolon}{\kern0pt}\ \isaconst{prf{\isacharunderscore}{\kern0pt}derives{\isachardot}{\kern0pt}valid}\ {\isacharparenleft}{\kern0pt}\isaconst{gz{\isacharunderscore}{\kern0pt}zder}\ {\isacharparenleft}{\kern0pt}{\isasymlambda}{\isacharunderscore}{\kern0pt}{\isachardot}{\kern0pt}\ \isaconst{True}{\isacharparenright}{\kern0pt}\ {\isacharparenleft}{\kern0pt}{\isasymlambda}\isabound{c}{\isachardot}{\kern0pt}\ \isabound{c}\ {\isasymnoteq}\ \isaconst{zf{\isacharunderscore}{\kern0pt}syntax{\isachardot}{\kern0pt}zf{\isacharunderscore}{\kern0pt}inf}\ {\isasymlbrace}\isaconst{roNot}{\isasymrbrace}\ {\isasymlbrace}\isaconst{roOr}{\isasymrbrace}\ {\isasymlbrace}\isaconst{roEq}{\isasymrbrace}\ {\isadigit{1}}{\isadigit{0}}\ {\isadigit{1}}{\isadigit{1}}{\isacharparenright}{\kern0pt}\ \isavar{wac}{\isacharparenright}{\kern0pt}\ \isavar{P}{\isacharsemicolon}{\kern0pt}\ \isaconst{zf{\isacharunderscore}{\kern0pt}syntax{\isachardot}{\kern0pt}zz{\isacharunderscore}{\kern0pt}zwf{\isacharunderscore}{\kern0pt}prf}\ {\isasymlbrace}\isaconst{roNot}{\isasymrbrace}\ {\isasymlbrace}\isaconst{roOr}{\isasymrbrace}\ {\isasymlbrace}\isaconst{roEq}{\isasymrbrace}\ {\isadigit{1}}{\isadigit{0}}\ {\isadigit{1}}{\isadigit{1}}\ \isavar{P}{\isacharsemicolon}{\kern0pt}\ \isavar{P}\ {\isasymC}{\isasymlbrakk}{\isacharbraceleft}{\kern0pt}{\isacharbar}{\kern0pt}{\isacharbar}{\kern0pt}{\isacharbraceright}{\kern0pt}\ {\isasymturnstile}\ \isactrlbold {\isasymnot}\isactrlbold v\isactrlsub {\isadigit{0}}\ \isactrlbold {\isacharequal}{\kern0pt}\ \isactrlbold v\isactrlsub {\isadigit{0}}{\isasymrbrakk}{\isasymrbrakk}\ {\isasymLongrightarrow}\ \isavar{ent}\ {\isacharbraceleft}{\kern0pt}{\isacharbar}{\kern0pt}{\isacharbar}{\kern0pt}{\isacharbraceright}{\kern0pt}\ {\isacharparenleft}{\kern0pt}\isactrlbold {\isadigit{0}}\ \isactrlbold {\isacharequal}{\kern0pt}\ \isactrlbold {\isadigit{1}}{\isacharparenright}{\kern0pt}}%
}%
\SNIP{Hybrids-Paper-Statements:thm:gz-zf-embed-fin+1-0}{%
\isakeywordONE{thm}\isamarkupfalse%
\ gz{\isacharunderscore}{\kern0pt}zf{\isacharunderscore}{\kern0pt}embed{\isacharunderscore}{\kern0pt}fin%
\isanewline%
}%
\SNIP{Hybrids-Paper-Statements:thm:gz-zf-embed-fin+1-1}{%
\isa{{\isasymlbrakk}\isaconst{gzfW{\isacharunderscore}{\kern0pt}fin}\ \isavar{sS}\ \isavar{sEq}\ \isavar{sMem}\ \isavar{sAll}\ \isavar{W}\ \isavar{HS}\ \isavar{ent}\ \isavar{sEmp}\ \isavar{sPair}\ \isavar{sUni}\ \isavar{sPow}\ \isavar{sSep}\ \isavar{sRep}\ \isavar{sCh}{\isacharsemicolon}{\kern0pt}\ \isaconst{prf{\isacharunderscore}{\kern0pt}derives{\isachardot}{\kern0pt}valid}\ {\isacharparenleft}{\kern0pt}\isaconst{gz{\isacharunderscore}{\kern0pt}zder}\ {\isacharparenleft}{\kern0pt}{\isasymlambda}{\isacharunderscore}{\kern0pt}{\isachardot}{\kern0pt}\ \isaconst{True}{\isacharparenright}{\kern0pt}\ {\isacharparenleft}{\kern0pt}{\isasymlambda}\isabound{c}{\isachardot}{\kern0pt}\ \isabound{c}\ {\isasymnoteq}\ \isaconst{zf{\isacharunderscore}{\kern0pt}syntax{\isachardot}{\kern0pt}zf{\isacharunderscore}{\kern0pt}inf}\ {\isasymlbrace}\isaconst{roNot}{\isasymrbrace}\ {\isasymlbrace}\isaconst{roOr}{\isasymrbrace}\ {\isasymlbrace}\isaconst{roEq}{\isasymrbrace}\ {\isadigit{1}}{\isadigit{0}}\ {\isadigit{1}}{\isadigit{1}}{\isacharparenright}{\kern0pt}\ \isavar{wac}{\isacharparenright}{\kern0pt}\ \isavar{P}{\isacharsemicolon}{\kern0pt}\ \isaconst{zf{\isacharunderscore}{\kern0pt}syntax{\isachardot}{\kern0pt}zz{\isacharunderscore}{\kern0pt}zwf{\isacharunderscore}{\kern0pt}prf}\ {\isasymlbrace}\isaconst{roNot}{\isasymrbrace}\ {\isasymlbrace}\isaconst{roOr}{\isasymrbrace}\ {\isasymlbrace}\isaconst{roEq}{\isasymrbrace}\ {\isadigit{1}}{\isadigit{0}}\ {\isadigit{1}}{\isadigit{1}}\ \isavar{P}{\isacharsemicolon}{\kern0pt}\ \isavar{P}\ {\isasymC}{\isasymlbrakk}\isavar{{\isasymGamma}}\ {\isasymturnstile}\ \isavar{c}{\isasymrbrakk}{\isasymrbrakk}\ {\isasymLongrightarrow}\ \isaconst{gsetW{\isachardot}{\kern0pt}gz{\isacharunderscore}{\kern0pt}J}\ \isavar{sS}\ \isavar{sEq}\ \isavar{sMem}\ \isavar{sAll}\ \isavar{ent}\ \isavar{{\isasymGamma}}\ \isavar{c}}%
}%
\SNIP{Hybrids-Paper-Statements:context:gzf-eval+5-0}{%
\isakeywordONE{context}\isamarkupfalse%
\ gzf{\isacharunderscore}{\kern0pt}eval%
}%
\SNIP{Hybrids-Paper-Statements:thm:gz-gz-wmodel-bridge+1-0}{%
\isakeywordONE{thm}\isamarkupfalse%
\ gz{\isacharunderscore}{\kern0pt}gz{\isacharunderscore}{\kern0pt}wmodel{\isacharunderscore}{\kern0pt}bridge%
\isanewline%
}%
\SNIP{Hybrids-Paper-Statements:thm:gz-gz-wmodel-bridge+1-1}{%
\isa{\isaconst{gz{\isacharunderscore}{\kern0pt}fpmodel}\ \isavar{mem}\ \isavar{memp}\ \isavar{mpair}\ \isavar{muni}\ \isavar{mpow}\ \isavar{mrep}\ \isavar{msep}\ \isavar{momg}\ \isavar{mch}\ {\isacharparenleft}{\kern0pt}\isaconst{gzf{\isacharunderscore}{\kern0pt}eval{\isachardot}{\kern0pt}gzh}\ \isavar{mem}\ \isavar{memp}\ \isavar{mpair}\ \isavar{muni}\ \isavar{mpow}\ \isavar{mrep}\ \isavar{msep}\ \isavar{momg}\ \isavar{mch}{\isacharparenright}{\kern0pt}\ {\isacharparenleft}{\kern0pt}\isaconst{gzf{\isacharunderscore}{\kern0pt}eval{\isachardot}{\kern0pt}gzv}\ \isavar{mem}\ \isavar{memp}\ \isavar{mpair}\ \isavar{muni}\ \isavar{mpow}\ \isavar{mrep}\ \isavar{msep}\ \isavar{momg}\ \isavar{mch}{\isacharparenright}{\kern0pt}\ {\isacharequal}{\kern0pt}\ \isaconst{gz{\isacharunderscore}{\kern0pt}wmodel}\ \isavar{mem}\ \isavar{memp}\ \isavar{mpair}\ \isavar{muni}\ \isavar{mpow}\ \isavar{mrep}\ \isavar{msep}\ \isavar{momg}\ \isavar{mch}}%
}%
\SNIP{Hybrids-Paper-Statements:thm:gzcm-inst1-core+1-0}{%
\isakeywordONE{thm}\isamarkupfalse%
\ gzcm{\isacharunderscore}{\kern0pt}inst{\isadigit{1}}{\isacharunderscore}{\kern0pt}core%
\isanewline%
}%
\SNIP{Hybrids-Paper-Statements:thm:gzcm-inst1-core+1-1}{%
\isa{\isaconst{zf{\isacharunderscore}{\kern0pt}model{\isacharunderscore}{\kern0pt}core}\ \isavar{mem}\ \isavar{memp}\ \isavar{mpair}\ \isavar{muni}\ \isavar{mpow}\ \isavar{mrep}\ \isavar{msep}\ \isavar{mch}\ {\isasymLongrightarrow}\ \isaconst{gzcm{\isacharunderscore}{\kern0pt}model{\isadigit{1}}{\isacharunderscore}{\kern0pt}core}\ \isavar{mem}\ \isavar{memp}\ \isavar{mpair}\ \isavar{muni}\ \isavar{mpow}\ \isavar{mrep}\ \isavar{msep}\ \isavar{momg}\ \isavar{mch}\ {\isacharparenleft}{\kern0pt}\isaconst{gzf{\isacharunderscore}{\kern0pt}eval{\isachardot}{\kern0pt}gzh}\ \isavar{mem}\ \isavar{memp}\ \isavar{mpair}\ \isavar{muni}\ \isavar{mpow}\ \isavar{mrep}\ \isavar{msep}\ \isavar{momg}\ \isavar{mch}{\isacharparenright}{\kern0pt}\ {\isacharparenleft}{\kern0pt}\isaconst{gzf{\isacharunderscore}{\kern0pt}eval{\isachardot}{\kern0pt}gzv}\ \isavar{mem}\ \isavar{memp}\ \isavar{mpair}\ \isavar{muni}\ \isavar{mpow}\ \isavar{mrep}\ \isavar{msep}\ \isavar{momg}\ \isavar{mch}{\isacharparenright}{\kern0pt}\ {\isacharparenleft}{\kern0pt}\isaconst{gzcmS}\ \isavar{mem}\ {\isacharparenleft}{\kern0pt}\isaconst{gzf{\isacharunderscore}{\kern0pt}eval{\isachardot}{\kern0pt}gzv}\ \isavar{mem}\ \isavar{memp}\ \isavar{mpair}\ \isavar{muni}\ \isavar{mpow}\ \isavar{mrep}\ \isavar{msep}\ \isavar{momg}\ \isavar{mch}{\isacharparenright}{\kern0pt}{\isacharparenright}{\kern0pt}\ {\isacharparenleft}{\kern0pt}\isaconst{gzcmR}\ \isavar{mem}\ {\isacharparenleft}{\kern0pt}\isaconst{gzf{\isacharunderscore}{\kern0pt}eval{\isachardot}{\kern0pt}gzv}\ \isavar{mem}\ \isavar{memp}\ \isavar{mpair}\ \isavar{muni}\ \isavar{mpow}\ \isavar{mrep}\ \isavar{msep}\ \isavar{momg}\ \isavar{mch}{\isacharparenright}{\kern0pt}{\isacharparenright}{\kern0pt}\ {\isacharparenleft}{\kern0pt}\isaconst{gz{\isacharunderscore}{\kern0pt}fp{\isachardot}{\kern0pt}gzcmMotE}\ {\isacharparenleft}{\kern0pt}\isaconst{gzf{\isacharunderscore}{\kern0pt}eval{\isachardot}{\kern0pt}gzh}\ \isavar{mem}\ \isavar{memp}\ \isavar{mpair}\ \isavar{muni}\ \isavar{mpow}\ \isavar{mrep}\ \isavar{msep}\ \isavar{momg}\ \isavar{mch}{\isacharparenright}{\kern0pt}\ {\isacharparenleft}{\kern0pt}\isaconst{gzf{\isacharunderscore}{\kern0pt}eval{\isachardot}{\kern0pt}gzv}\ \isavar{mem}\ \isavar{memp}\ \isavar{mpair}\ \isavar{muni}\ \isavar{mpow}\ \isavar{mrep}\ \isavar{msep}\ \isavar{momg}\ \isavar{mch}{\isacharparenright}{\kern0pt}{\isacharparenright}{\kern0pt}}%
}%
\SNIP{Hybrids-Paper-Statements:thm:gz-lfp-inst+1-0}{%
\isakeywordONE{thm}\isamarkupfalse%
\ gz{\isacharunderscore}{\kern0pt}lfp{\isacharunderscore}{\kern0pt}inst%
\isanewline%
}%
\SNIP{Hybrids-Paper-Statements:thm:gz-lfp-inst+1-1}{%
\isa{\isaconst{gz{\isacharunderscore}{\kern0pt}lfp}\ \isavar{mem}\ \isavar{memp}\ \isavar{mpair}\ \isavar{muni}\ \isavar{mpow}\ \isavar{mrep}\ \isavar{msep}\ \isavar{momg}\ \isavar{mch}\ {\isacharparenleft}{\kern0pt}\isaconst{gzf{\isacharunderscore}{\kern0pt}eval{\isachardot}{\kern0pt}gzh}\ \isavar{mem}\ \isavar{memp}\ \isavar{mpair}\ \isavar{muni}\ \isavar{mpow}\ \isavar{mrep}\ \isavar{msep}\ \isavar{momg}\ \isavar{mch}{\isacharparenright}{\kern0pt}\ {\isacharparenleft}{\kern0pt}\isaconst{gzf{\isacharunderscore}{\kern0pt}eval{\isachardot}{\kern0pt}gzv}\ \isavar{mem}\ \isavar{memp}\ \isavar{mpair}\ \isavar{muni}\ \isavar{mpow}\ \isavar{mrep}\ \isavar{msep}\ \isavar{momg}\ \isavar{mch}{\isacharparenright}{\kern0pt}}%
}%
\SNIP{Hybrids-Paper-Statements:thm:gzf-arith-true-w+2-0}{%
\isakeywordONE{thm}\isamarkupfalse%
\ gzf{\isacharunderscore}{\kern0pt}arith{\isacharunderscore}{\kern0pt}true{\isacharunderscore}{\kern0pt}w%
\isanewline%
}%
\SNIP{Hybrids-Paper-Statements:thm:gzf-arith-true-w+2-1}{%
\isa{{\isasymlbrakk}\isaconst{gz{\isacharunderscore}{\kern0pt}wmodel}\ \isavar{mem}\ \isavar{memp}\ \isavar{mpair}\ \isavar{muni}\ \isavar{mpow}\ \isavar{mrep}\ \isavar{msep}\ \isavar{momg}\ \isavar{mch}{\isacharsemicolon}{\kern0pt}\ \isaconst{gzf{\isacharunderscore}{\kern0pt}ent}\ \isavar{gp}\ {\isacharbraceleft}{\kern0pt}{\isacharbar}{\kern0pt}{\isacharbar}{\kern0pt}{\isacharbraceright}{\kern0pt}\ \isavar{c}{\isacharsemicolon}{\kern0pt}\ \isaconst{wft}\ \isavar{c}{\isacharsemicolon}{\kern0pt}\ \isaconst{Syntax{\isacharunderscore}{\kern0pt}Term{\isachardot}{\kern0pt}closed}\ \isavar{c}{\isasymrbrakk}\ {\isasymLongrightarrow}\ \isaconst{omv}\ \isavar{c}\ {\isasymlbrace}\isaconst{True}{\isasymrbrace}}%
}%
\SNIP{Hybrids-Paper-Statements:thm:gzf-sound-fin+3-0}{%
\isakeywordONE{thm}\isamarkupfalse%
\ gzf{\isacharunderscore}{\kern0pt}sound{\isacharunderscore}{\kern0pt}fin%
\isanewline%
}%
\SNIP{Hybrids-Paper-Statements:thm:gzf-sound-fin+3-1}{%
\isa{{\isasymlbrakk}\isaconst{zf{\isacharunderscore}{\kern0pt}model{\isacharunderscore}{\kern0pt}core}\ \isavar{mem}\ \isavar{memp}\ \isavar{mpair}\ \isavar{muni}\ \isavar{mpow}\ \isavar{mrep}\ \isavar{msep}\ \isavar{mch}{\isacharsemicolon}{\kern0pt}\ \isaconst{PInf}\ {\isasymnotin}\ \isavar{gp}{\isasymrbrakk}\ {\isasymLongrightarrow}\ {\isasymnot}\ \isaconst{gzf{\isacharunderscore}{\kern0pt}ent}\ \isavar{gp}\ {\isacharbraceleft}{\kern0pt}{\isacharbar}{\kern0pt}{\isacharbar}{\kern0pt}{\isacharbraceright}{\kern0pt}\ {\isacharparenleft}{\kern0pt}\isactrlbold {\isadigit{0}}\ \isactrlbold {\isacharequal}{\kern0pt}\ \isactrlbold {\isadigit{1}}{\isacharparenright}{\kern0pt}}%
}%
\SNIP{Hybrids-Paper-Statements:thm:gzJW-D+3-0}{%
\isakeywordONE{thm}\isamarkupfalse%
\ gzJW{\isacharunderscore}{\kern0pt}D%
\isanewline%
}%
\SNIP{Hybrids-Paper-Statements:thm:gzJW-D+3-1}{%
\isa{{\isasymlbrakk}\isaconst{gzf{\isacharunderscore}{\kern0pt}eval{\isachardot}{\kern0pt}gzJW}\ \isavar{mem}\ \isavar{memp}\ \isavar{mpair}\ \isavar{muni}\ \isavar{mpow}\ \isavar{mrep}\ \isavar{msep}\ \isavar{momg}\ \isavar{mch}\ \isavar{{\isasymGamma}}\ \isavar{c}{\isacharsemicolon}{\kern0pt}\ {\isasymforall}\isabound{v}{\isachardot}{\kern0pt}\ \isaconst{wftx}\ \isaconst{gzE}\ {\isacharparenleft}{\kern0pt}\isavar{{\isasymsigma}}\ \isabound{v}{\isacharparenright}{\kern0pt}{\isacharsemicolon}{\kern0pt}\ {\isasymAnd}\isabound{h}{\isachardot}{\kern0pt}\ \isabound{h}\ {\isacharbar}{\kern0pt}{\isasymin}{\isacharbar}{\kern0pt}\ \isavar{{\isasymGamma}}\ {\isasymLongrightarrow}\ \isaconst{gzf{\isacharunderscore}{\kern0pt}eval{\isachardot}{\kern0pt}gzv}\ \isavar{mem}\ \isavar{memp}\ \isavar{mpair}\ \isavar{muni}\ \isavar{mpow}\ \isavar{mrep}\ \isavar{msep}\ \isavar{momg}\ \isavar{mch}\ \isavar{{\isasymrho}}\ {\isacharparenleft}{\kern0pt}\isavar{{\isasymsigma}}\ {\isasymdownharpoonleft}\ \isabound{h}{\isacharparenright}{\kern0pt}\ {\isacharparenleft}{\kern0pt}\isaconst{VN}\ {\isasymlbrace}\isaconst{True}{\isasymrbrace}{\isacharparenright}{\kern0pt}{\isasymrbrakk}\ {\isasymLongrightarrow}\ \isaconst{gzf{\isacharunderscore}{\kern0pt}eval{\isachardot}{\kern0pt}gzv}\ \isavar{mem}\ \isavar{memp}\ \isavar{mpair}\ \isavar{muni}\ \isavar{mpow}\ \isavar{mrep}\ \isavar{msep}\ \isavar{momg}\ \isavar{mch}\ \isavar{{\isasymrho}}\ {\isacharparenleft}{\kern0pt}\isavar{{\isasymsigma}}\ {\isasymdownharpoonleft}\ \isavar{c}{\isacharparenright}{\kern0pt}\ {\isacharparenleft}{\kern0pt}\isaconst{VN}\ {\isasymlbrace}\isaconst{True}{\isasymrbrace}{\isacharparenright}{\kern0pt}}%
}%
\SNIP{Hybrids-Paper-Statements:thm:gzJW-consistent+3-0}{%
\isakeywordONE{thm}\isamarkupfalse%
\ gzJW{\isacharunderscore}{\kern0pt}consistent%
\isanewline%
}%
\SNIP{Hybrids-Paper-Statements:thm:gzJW-consistent+3-1}{%
\isa{{\isasymnot}\ \isaconst{gzf{\isacharunderscore}{\kern0pt}eval{\isachardot}{\kern0pt}gzJW}\ \isavar{mem}\ \isavar{memp}\ \isavar{mpair}\ \isavar{muni}\ \isavar{mpow}\ \isavar{mrep}\ \isavar{msep}\ \isavar{momg}\ \isavar{mch}\ {\isacharbraceleft}{\kern0pt}{\isacharbar}{\kern0pt}{\isacharbar}{\kern0pt}{\isacharbraceright}{\kern0pt}\ {\isacharparenleft}{\kern0pt}\isactrlbold {\isadigit{0}}\ \isactrlbold {\isacharequal}{\kern0pt}\ \isactrlbold {\isadigit{1}}{\isacharparenright}{\kern0pt}}%
}%
\SNIP{Hybrids-Paper-Statements:thm:gzJW-gcalc-sig-nind+3-0}{%
\isakeywordONE{thm}\isamarkupfalse%
\ gzJW{\isacharunderscore}{\kern0pt}gcalc{\isacharunderscore}{\kern0pt}sig{\isacharunderscore}{\kern0pt}nind%
\isanewline%
}%
\SNIP{Hybrids-Paper-Statements:thm:gzJW-gcalc-sig-nind+3-1}{%
\isa{\isaconst{gcalc{\isacharunderscore}{\kern0pt}sig{\isacharunderscore}{\kern0pt}nind}\ {\isacharparenleft}{\kern0pt}\isaconst{wftx}\ \isaconst{gzE}{\isacharparenright}{\kern0pt}\ {\isacharparenleft}{\kern0pt}\isaconst{hstepx}\ \isaconst{gzE}{\isacharparenright}{\kern0pt}\ {\isacharparenleft}{\kern0pt}\isaconst{gzf{\isacharunderscore}{\kern0pt}eval{\isachardot}{\kern0pt}gzJW}\ \isavar{mem}\ \isavar{memp}\ \isavar{mpair}\ \isavar{muni}\ \isavar{mpow}\ \isavar{mrep}\ \isavar{msep}\ \isavar{momg}\ \isavar{mch}{\isacharparenright}{\kern0pt}}%
}%
\SNIP{Hybrids-Paper-Statements:thm:gzJW-gs-sati+3-0}{%
\isakeywordONE{thm}\isamarkupfalse%
\ gzJW{\isacharunderscore}{\kern0pt}gs{\isacharunderscore}{\kern0pt}sati%
\isanewline%
}%
\SNIP{Hybrids-Paper-Statements:thm:gzJW-gs-sati+3-1}{%
\isa{\isaconst{gzf{\isacharunderscore}{\kern0pt}eval{\isachardot}{\kern0pt}gzJW}\ \isavar{mem}\ \isavar{memp}\ \isavar{mpair}\ \isavar{muni}\ \isavar{mpow}\ \isavar{mrep}\ \isavar{msep}\ \isavar{momg}\ \isavar{mch}\ \isavar{{\isasymGamma}}\ {\isacharparenleft}{\kern0pt}\isaconst{gzAll}\ {\isacharparenleft}{\kern0pt}\isactrlbold {\isasymlambda}{\isacharparenleft}{\kern0pt}{\isacharparenleft}{\kern0pt}{\isasymupharpoonleft}\isavar{f}{\isacharparenright}{\kern0pt}\ \isactrlbold {\isasymcdot}\ \isactrlbold v\isactrlsub {\isadigit{0}}\ \isactrlbold B{\isacharparenright}{\kern0pt}{\isacharparenright}{\kern0pt}{\isacharparenright}{\kern0pt}\ {\isasymLongrightarrow}\ \isaconst{gzf{\isacharunderscore}{\kern0pt}eval{\isachardot}{\kern0pt}gzJW}\ \isavar{mem}\ \isavar{memp}\ \isavar{mpair}\ \isavar{muni}\ \isavar{mpow}\ \isavar{mrep}\ \isavar{msep}\ \isavar{momg}\ \isavar{mch}\ \isavar{{\isasymGamma}}\ {\isacharparenleft}{\kern0pt}\isaconst{gzAll}\ \isavar{f}\ \isactrlbold B{\isacharparenright}{\kern0pt}}%
}%
\SNIP{Hybrids-Paper-Statements:thm:gzJW-gs-sep-memD-w+3-0}{%
\isakeywordONE{thm}\isamarkupfalse%
\ gzJW{\isacharunderscore}{\kern0pt}gs{\isacharunderscore}{\kern0pt}sep{\isacharunderscore}{\kern0pt}memD{\isacharunderscore}{\kern0pt}w%
\isanewline%
}%
\SNIP{Hybrids-Paper-Statements:thm:gzJW-gs-sep-memD-w+3-1}{%
\isa{{\isasymlbrakk}\isaconst{gzw{\isacharunderscore}{\kern0pt}sep}\ \isavar{mem}\ \isavar{memp}\ \isavar{mpair}\ \isavar{muni}\ \isavar{mpow}\ \isavar{mrep}\ \isavar{msep}\ \isavar{momg}\ \isavar{mch}{\isacharsemicolon}{\kern0pt}\ \isaconst{gzf{\isacharunderscore}{\kern0pt}eval{\isachardot}{\kern0pt}gzJW}\ \isavar{mem}\ \isavar{memp}\ \isavar{mpair}\ \isavar{muni}\ \isavar{mpow}\ \isavar{mrep}\ \isavar{msep}\ \isavar{momg}\ \isavar{mch}\ \isavar{{\isasymGamma}}\ {\isacharparenleft}{\kern0pt}\isaconst{gzS}\ \isavar{a}{\isacharparenright}{\kern0pt}{\isacharsemicolon}{\kern0pt}\ \isaconst{gzf{\isacharunderscore}{\kern0pt}eval{\isachardot}{\kern0pt}gzJW}\ \isavar{mem}\ \isavar{memp}\ \isavar{mpair}\ \isavar{muni}\ \isavar{mpow}\ \isavar{mrep}\ \isavar{msep}\ \isavar{momg}\ \isavar{mch}\ \isavar{{\isasymGamma}}\ {\isacharparenleft}{\kern0pt}\isaconst{gset{\isacharunderscore}{\kern0pt}ops{\isachardot}{\kern0pt}sBall}\ \isaconst{gzMem}\ \isaconst{gzAll}\ \isavar{a}\ {\isacharparenleft}{\kern0pt}\isactrlbold {\isasymlambda}{\isacharparenleft}{\kern0pt}{\isacharparenleft}{\kern0pt}{\isasymupharpoonleft}\isavar{f}{\isacharparenright}{\kern0pt}\ \isactrlbold {\isasymcdot}\ \isactrlbold v\isactrlsub {\isadigit{0}}\ \isactrlbold B{\isacharparenright}{\kern0pt}{\isacharparenright}{\kern0pt}{\isacharparenright}{\kern0pt}{\isacharsemicolon}{\kern0pt}\ \isaconst{gzf{\isacharunderscore}{\kern0pt}eval{\isachardot}{\kern0pt}gzJW}\ \isavar{mem}\ \isavar{memp}\ \isavar{mpair}\ \isavar{muni}\ \isavar{mpow}\ \isavar{mrep}\ \isavar{msep}\ \isavar{momg}\ \isavar{mch}\ \isavar{{\isasymGamma}}\ {\isacharparenleft}{\kern0pt}\isaconst{gzMem}\ \isavar{x}\ {\isacharparenleft}{\kern0pt}\isaconst{gzSep}\ \isavar{a}\ \isavar{f}{\isacharparenright}{\kern0pt}{\isacharparenright}{\kern0pt}{\isasymrbrakk}\ {\isasymLongrightarrow}\ \isaconst{gzf{\isacharunderscore}{\kern0pt}eval{\isachardot}{\kern0pt}gzJW}\ \isavar{mem}\ \isavar{memp}\ \isavar{mpair}\ \isavar{muni}\ \isavar{mpow}\ \isavar{mrep}\ \isavar{msep}\ \isavar{momg}\ \isavar{mch}\ \isavar{{\isasymGamma}}\ {\isacharparenleft}{\kern0pt}\isaconst{gzMem}\ \isavar{x}\ \isavar{a}\ \isactrlbold {\isasymand}\ \isavar{f}\ \isactrlbold {\isasymcdot}\ \isavar{x}{\isacharparenright}{\kern0pt}}%
}%
\SNIP{Hybrids-Paper-Statements:thm:gzJW-gzfW-w+3-0}{%
\isakeywordONE{thm}\isamarkupfalse%
\ gzJW{\isacharunderscore}{\kern0pt}gzfW{\isacharunderscore}{\kern0pt}w%
\isanewline%
}%
\SNIP{Hybrids-Paper-Statements:thm:gzJW-gzfW-w+3-1}{%
\isa{\isaconst{gz{\isacharunderscore}{\kern0pt}wmodel}\ \isavar{mem}\ \isavar{memp}\ \isavar{mpair}\ \isavar{muni}\ \isavar{mpow}\ \isavar{mrep}\ \isavar{msep}\ \isavar{momg}\ \isavar{mch}\ {\isasymLongrightarrow}\ \isaconst{gzfW}\ \isaconst{gzS}\ \isaconst{gzEq}\ \isaconst{gzMem}\ \isaconst{gzAll}\ {\isacharparenleft}{\kern0pt}\isaconst{wftx}\ \isaconst{gzE}{\isacharparenright}{\kern0pt}\ {\isacharparenleft}{\kern0pt}\isaconst{hstepx}\ \isaconst{gzE}{\isacharparenright}{\kern0pt}\ {\isacharparenleft}{\kern0pt}\isaconst{gzf{\isacharunderscore}{\kern0pt}eval{\isachardot}{\kern0pt}gzJW}\ \isavar{mem}\ \isavar{memp}\ \isavar{mpair}\ \isavar{muni}\ \isavar{mpow}\ \isavar{mrep}\ \isavar{msep}\ \isavar{momg}\ \isavar{mch}{\isacharparenright}{\kern0pt}\ \isaconst{gzEmp}\ \isaconst{gzPair}\ \isaconst{gzUni}\ \isaconst{gzPow}\ \isaconst{gzSep}\ \isaconst{gzRep}\ \isaconst{gzCh}\ \isaconst{gzOmg}}%
}%
\SNIP{Hybrids-Paper-Statements:thm:gzJW-recs+3-0}{%
\isakeywordONE{thm}\isamarkupfalse%
\ gzJW{\isacharunderscore}{\kern0pt}recs%
\isanewline%
}%
\SNIP{Hybrids-Paper-Statements:thm:gzJW-recs+3-1}{%
\isa{\isaconst{gsetW{\isacharunderscore}{\kern0pt}recs}\ \isaconst{gzS}\ \isaconst{gzEq}\ \isaconst{gzMem}\ \isaconst{gzAll}\ {\isacharparenleft}{\kern0pt}\isaconst{wftx}\ \isaconst{gzE}{\isacharparenright}{\kern0pt}\ {\isacharparenleft}{\kern0pt}\isaconst{hstepx}\ \isaconst{gzE}{\isacharparenright}{\kern0pt}\ {\isacharparenleft}{\kern0pt}\isaconst{gzf{\isacharunderscore}{\kern0pt}eval{\isachardot}{\kern0pt}gzJW}\ \isavar{mem}\ \isavar{memp}\ \isavar{mpair}\ \isavar{muni}\ \isavar{mpow}\ \isavar{mrep}\ \isavar{msep}\ \isavar{momg}\ \isavar{mch}{\isacharparenright}{\kern0pt}}%
}%
\SNIP{Hybrids-Paper-Statements:thm:gz-All-F+3-0}{%
\isakeywordONE{thm}\isamarkupfalse%
\ gz{\isacharunderscore}{\kern0pt}All{\isacharunderscore}{\kern0pt}F%
\isanewline%
}%
\SNIP{Hybrids-Paper-Statements:thm:gz-All-F+3-1}{%
\isa{\isaconst{gzf{\isacharunderscore}{\kern0pt}eval{\isachardot}{\kern0pt}gzv}\ \isavar{mem}\ \isavar{memp}\ \isavar{mpair}\ \isavar{muni}\ \isavar{mpow}\ \isavar{mrep}\ \isavar{msep}\ \isavar{momg}\ \isavar{mch}\ \isavar{{\isasymrho}}\ {\isacharparenleft}{\kern0pt}\isaconst{gzAll}\ \isavar{f}{\isacharparenright}{\kern0pt}\ {\isacharparenleft}{\kern0pt}\isaconst{VN}\ {\isasymlbrace}\isaconst{False}{\isasymrbrace}{\isacharparenright}{\kern0pt}\ {\isacharequal}{\kern0pt}\ {\isacharparenleft}{\kern0pt}{\isasymexists}\isabound{x}{\isachardot}{\kern0pt}\ \isaconst{gzf{\isacharunderscore}{\kern0pt}eval{\isachardot}{\kern0pt}gzv}\ \isavar{mem}\ \isavar{memp}\ \isavar{mpair}\ \isavar{muni}\ \isavar{mpow}\ \isavar{mrep}\ \isavar{msep}\ \isavar{momg}\ \isavar{mch}\ {\isacharparenleft}{\kern0pt}\isaconst{case{\isacharunderscore}{\kern0pt}nat}\ {\isacharparenleft}{\kern0pt}\isaconst{VS}\ \isabound{x}{\isacharparenright}{\kern0pt}\ \isavar{{\isasymrho}}{\isacharparenright}{\kern0pt}\ {\isacharparenleft}{\kern0pt}{\isacharparenleft}{\kern0pt}{\isasymupharpoonleft}\isavar{f}{\isacharparenright}{\kern0pt}\ \isactrlbold {\isasymcdot}\ \isactrlbold v\isactrlsub {\isadigit{0}}{\isacharparenright}{\kern0pt}\ {\isacharparenleft}{\kern0pt}\isaconst{VN}\ {\isasymlbrace}\isaconst{False}{\isasymrbrace}{\isacharparenright}{\kern0pt}{\isacharparenright}{\kern0pt}}%
}%
\SNIP{Hybrids-Paper-Statements:thm:gz-All-T+3-0}{%
\isakeywordONE{thm}\isamarkupfalse%
\ gz{\isacharunderscore}{\kern0pt}All{\isacharunderscore}{\kern0pt}T%
\isanewline%
}%
\SNIP{Hybrids-Paper-Statements:thm:gz-All-T+3-1}{%
\isa{\isaconst{gzf{\isacharunderscore}{\kern0pt}eval{\isachardot}{\kern0pt}gzv}\ \isavar{mem}\ \isavar{memp}\ \isavar{mpair}\ \isavar{muni}\ \isavar{mpow}\ \isavar{mrep}\ \isavar{msep}\ \isavar{momg}\ \isavar{mch}\ \isavar{{\isasymrho}}\ {\isacharparenleft}{\kern0pt}\isaconst{gzAll}\ \isavar{f}{\isacharparenright}{\kern0pt}\ {\isacharparenleft}{\kern0pt}\isaconst{VN}\ {\isasymlbrace}\isaconst{True}{\isasymrbrace}{\isacharparenright}{\kern0pt}\ {\isacharequal}{\kern0pt}\ {\isacharparenleft}{\kern0pt}{\isasymforall}\isabound{x}{\isachardot}{\kern0pt}\ \isaconst{gzf{\isacharunderscore}{\kern0pt}eval{\isachardot}{\kern0pt}gzv}\ \isavar{mem}\ \isavar{memp}\ \isavar{mpair}\ \isavar{muni}\ \isavar{mpow}\ \isavar{mrep}\ \isavar{msep}\ \isavar{momg}\ \isavar{mch}\ {\isacharparenleft}{\kern0pt}\isaconst{case{\isacharunderscore}{\kern0pt}nat}\ {\isacharparenleft}{\kern0pt}\isaconst{VS}\ \isabound{x}{\isacharparenright}{\kern0pt}\ \isavar{{\isasymrho}}{\isacharparenright}{\kern0pt}\ {\isacharparenleft}{\kern0pt}{\isacharparenleft}{\kern0pt}{\isasymupharpoonleft}\isavar{f}{\isacharparenright}{\kern0pt}\ \isactrlbold {\isasymcdot}\ \isactrlbold v\isactrlsub {\isadigit{0}}{\isacharparenright}{\kern0pt}\ {\isacharparenleft}{\kern0pt}\isaconst{VN}\ {\isasymlbrace}\isaconst{True}{\isasymrbrace}{\isacharparenright}{\kern0pt}{\isacharparenright}{\kern0pt}}%
}%
\SNIP{Hybrids-Paper-Statements:thm:gz-Mem-TI+3-0}{%
\isakeywordONE{thm}\isamarkupfalse%
\ gz{\isacharunderscore}{\kern0pt}Mem{\isacharunderscore}{\kern0pt}TI%
\isanewline%
}%
\SNIP{Hybrids-Paper-Statements:thm:gz-Mem-TI+3-1}{%
\isa{{\isasymlbrakk}\isaconst{gzf{\isacharunderscore}{\kern0pt}eval{\isachardot}{\kern0pt}gzv}\ \isavar{mem}\ \isavar{memp}\ \isavar{mpair}\ \isavar{muni}\ \isavar{mpow}\ \isavar{mrep}\ \isavar{msep}\ \isavar{momg}\ \isavar{mch}\ \isavar{{\isasymrho}}\ \isavar{a}\ {\isacharparenleft}{\kern0pt}\isaconst{VS}\ \isavar{x}{\isacharparenright}{\kern0pt}{\isacharsemicolon}{\kern0pt}\ \isaconst{gzf{\isacharunderscore}{\kern0pt}eval{\isachardot}{\kern0pt}gzv}\ \isavar{mem}\ \isavar{memp}\ \isavar{mpair}\ \isavar{muni}\ \isavar{mpow}\ \isavar{mrep}\ \isavar{msep}\ \isavar{momg}\ \isavar{mch}\ \isavar{{\isasymrho}}\ \isavar{b}\ {\isacharparenleft}{\kern0pt}\isaconst{VS}\ \isavar{y}{\isacharparenright}{\kern0pt}{\isacharsemicolon}{\kern0pt}\ \isavar{mem}\ \isavar{x}\ \isavar{y}{\isasymrbrakk}\ {\isasymLongrightarrow}\ \isaconst{gzf{\isacharunderscore}{\kern0pt}eval{\isachardot}{\kern0pt}gzv}\ \isavar{mem}\ \isavar{memp}\ \isavar{mpair}\ \isavar{muni}\ \isavar{mpow}\ \isavar{mrep}\ \isavar{msep}\ \isavar{momg}\ \isavar{mch}\ \isavar{{\isasymrho}}\ {\isacharparenleft}{\kern0pt}\isaconst{gzMem}\ \isavar{a}\ \isavar{b}{\isacharparenright}{\kern0pt}\ {\isacharparenleft}{\kern0pt}\isaconst{VN}\ {\isasymlbrace}\isaconst{True}{\isasymrbrace}{\isacharparenright}{\kern0pt}}%
}%
\SNIP{Hybrids-Paper-Statements:thm:gz-SL+3-0}{%
\isakeywordONE{thm}\isamarkupfalse%
\ gz{\isacharunderscore}{\kern0pt}SL%
\isanewline%
}%
\SNIP{Hybrids-Paper-Statements:thm:gz-SL+3-1}{%
\isa{\isaconst{gzf{\isacharunderscore}{\kern0pt}eval{\isachardot}{\kern0pt}okV}\ \isavar{mem}\ \isavar{memp}\ \isavar{mpair}\ \isavar{muni}\ \isavar{mpow}\ \isavar{mrep}\ \isavar{msep}\ \isavar{momg}\ \isavar{mch}\ \isavar{{\isasymsigma}}\ \isavar{{\isasymrho}{\isadigit{0}}{\isachardot}{\kern0pt}{\isadigit{0}}}\ \isavar{{\isasymrho}}\ {\isasymLongrightarrow}\ \isaconst{gzf{\isacharunderscore}{\kern0pt}eval{\isachardot}{\kern0pt}gzv}\ \isavar{mem}\ \isavar{memp}\ \isavar{mpair}\ \isavar{muni}\ \isavar{mpow}\ \isavar{mrep}\ \isavar{msep}\ \isavar{momg}\ \isavar{mch}\ \isavar{{\isasymrho}{\isadigit{0}}{\isachardot}{\kern0pt}{\isadigit{0}}}\ {\isacharparenleft}{\kern0pt}\isavar{{\isasymsigma}}\ {\isasymdownharpoonleft}\ \isavar{t}{\isacharparenright}{\kern0pt}\ \isavar{r}\ {\isacharequal}{\kern0pt}\ \isaconst{gzf{\isacharunderscore}{\kern0pt}eval{\isachardot}{\kern0pt}gzv}\ \isavar{mem}\ \isavar{memp}\ \isavar{mpair}\ \isavar{muni}\ \isavar{mpow}\ \isavar{mrep}\ \isavar{msep}\ \isavar{momg}\ \isavar{mch}\ \isavar{{\isasymrho}}\ \isavar{t}\ \isavar{r}}%
}%
\SNIP{Hybrids-Paper-Statements:thm:gz-app-vinst+3-0}{%
\isakeywordONE{thm}\isamarkupfalse%
\ gz{\isacharunderscore}{\kern0pt}app{\isacharunderscore}{\kern0pt}vinst%
\isanewline%
}%
\SNIP{Hybrids-Paper-Statements:thm:gz-app-vinst+3-1}{%
\isa{\isaconst{gzf{\isacharunderscore}{\kern0pt}eval{\isachardot}{\kern0pt}gzv}\ \isavar{mem}\ \isavar{memp}\ \isavar{mpair}\ \isavar{muni}\ \isavar{mpow}\ \isavar{mrep}\ \isavar{msep}\ \isavar{momg}\ \isavar{mch}\ \isavar{{\isasymrho}}\ \isavar{a}\ \isavar{c}\ {\isasymLongrightarrow}\ \isaconst{gzf{\isacharunderscore}{\kern0pt}eval{\isachardot}{\kern0pt}gzv}\ \isavar{mem}\ \isavar{memp}\ \isavar{mpair}\ \isavar{muni}\ \isavar{mpow}\ \isavar{mrep}\ \isavar{msep}\ \isavar{momg}\ \isavar{mch}\ \isavar{{\isasymrho}}\ {\isacharparenleft}{\kern0pt}\isavar{f}\ \isactrlbold {\isasymcdot}\ \isavar{a}{\isacharparenright}{\kern0pt}\ \isavar{r}\ {\isacharequal}{\kern0pt}\ \isaconst{gzf{\isacharunderscore}{\kern0pt}eval{\isachardot}{\kern0pt}gzv}\ \isavar{mem}\ \isavar{memp}\ \isavar{mpair}\ \isavar{muni}\ \isavar{mpow}\ \isavar{mrep}\ \isavar{msep}\ \isavar{momg}\ \isavar{mch}\ {\isacharparenleft}{\kern0pt}\isaconst{case{\isacharunderscore}{\kern0pt}nat}\ \isavar{c}\ \isavar{{\isasymrho}}{\isacharparenright}{\kern0pt}\ {\isacharparenleft}{\kern0pt}{\isacharparenleft}{\kern0pt}{\isasymupharpoonleft}\isavar{f}{\isacharparenright}{\kern0pt}\ \isactrlbold {\isasymcdot}\ \isactrlbold v\isactrlsub {\isadigit{0}}{\isacharparenright}{\kern0pt}\ \isavar{r}}%
}%
\SNIP{Hybrids-Paper-Statements:thm:gz-dec-pred+3-0}{%
\isakeywordONE{thm}\isamarkupfalse%
\ gz{\isacharunderscore}{\kern0pt}dec{\isacharunderscore}{\kern0pt}pred%
\isanewline%
}%
\SNIP{Hybrids-Paper-Statements:thm:gz-dec-pred+3-1}{%
\isa{{\isasymexists}\isabound{b}{\isachardot}{\kern0pt}\ \isaconst{gzf{\isacharunderscore}{\kern0pt}eval{\isachardot}{\kern0pt}gzv}\ \isavar{mem}\ \isavar{memp}\ \isavar{mpair}\ \isavar{muni}\ \isavar{mpow}\ \isavar{mrep}\ \isavar{msep}\ \isavar{momg}\ \isavar{mch}\ \isavar{{\isasymrho}{\isacharprime}{\kern0pt}}\ \isavar{t}\ {\isacharparenleft}{\kern0pt}\isaconst{VN}\ {\isasymlbrace}\isabound{b}{\isasymrbrace}{\isacharparenright}{\kern0pt}\ {\isasymLongrightarrow}\ \isaconst{gzf{\isacharunderscore}{\kern0pt}eval{\isachardot}{\kern0pt}gzv}\ \isavar{mem}\ \isavar{memp}\ \isavar{mpair}\ \isavar{muni}\ \isavar{mpow}\ \isavar{mrep}\ \isavar{msep}\ \isavar{momg}\ \isavar{mch}\ \isavar{{\isasymrho}{\isacharprime}{\kern0pt}}\ \isavar{t}\ {\isacharparenleft}{\kern0pt}\isaconst{VN}\ {\isasymlbrace}\isaconst{gzf{\isacharunderscore}{\kern0pt}eval{\isachardot}{\kern0pt}gzv}\ \isavar{mem}\ \isavar{memp}\ \isavar{mpair}\ \isavar{muni}\ \isavar{mpow}\ \isavar{mrep}\ \isavar{msep}\ \isavar{momg}\ \isavar{mch}\ \isavar{{\isasymrho}{\isacharprime}{\kern0pt}}\ \isavar{t}\ {\isacharparenleft}{\kern0pt}\isaconst{VN}\ {\isasymlbrace}\isaconst{True}{\isasymrbrace}{\isacharparenright}{\kern0pt}{\isasymrbrace}{\isacharparenright}{\kern0pt}}%
}%
\SNIP{Hybrids-Paper-Statements:thm:gz-det-excl+2-0}{%
\isakeywordONE{thm}\isamarkupfalse%
\ gz{\isacharunderscore}{\kern0pt}det{\isacharunderscore}{\kern0pt}excl%
\isanewline%
}%
\SNIP{Hybrids-Paper-Statements:thm:gz-det-excl+2-1}{%
\isa{\isaconst{gzf{\isacharunderscore}{\kern0pt}eval{\isachardot}{\kern0pt}gzh}\ \isavar{mem}\ \isavar{memp}\ \isavar{mpair}\ \isavar{muni}\ \isavar{mpow}\ \isavar{mrep}\ \isavar{msep}\ \isavar{momg}\ \isavar{mch}\ \isavar{{\isasymrho}}\ \isavar{t}\ \isavar{w}\ {\isasymLongrightarrow}\ {\isacharparenleft}{\kern0pt}{\isasymforall}\isabound{w{\isacharprime}{\kern0pt}}{\isachardot}{\kern0pt}\ \isaconst{gzf{\isacharunderscore}{\kern0pt}eval{\isachardot}{\kern0pt}gzh}\ \isavar{mem}\ \isavar{memp}\ \isavar{mpair}\ \isavar{muni}\ \isavar{mpow}\ \isavar{mrep}\ \isavar{msep}\ \isavar{momg}\ \isavar{mch}\ \isavar{{\isasymrho}}\ \isavar{t}\ \isabound{w{\isacharprime}{\kern0pt}}\ {\isasymlongrightarrow}\ \isabound{w{\isacharprime}{\kern0pt}}\ {\isacharequal}{\kern0pt}\ \isavar{w}{\isacharparenright}{\kern0pt}\ {\isasymand}\ {\isacharparenleft}{\kern0pt}{\isasymforall}\isabound{r}{\isachardot}{\kern0pt}\ {\isasymnot}\ \isaconst{gzf{\isacharunderscore}{\kern0pt}eval{\isachardot}{\kern0pt}gzv}\ \isavar{mem}\ \isavar{memp}\ \isavar{mpair}\ \isavar{muni}\ \isavar{mpow}\ \isavar{mrep}\ \isavar{msep}\ \isavar{momg}\ \isavar{mch}\ \isavar{{\isasymrho}}\ \isavar{t}\ \isabound{r}{\isacharparenright}{\kern0pt}\isasep\isanewline%
}%
\SNIP{Hybrids-Paper-Statements:thm:gz-det-excl+2-2}{%
\isaconst{gzf{\isacharunderscore}{\kern0pt}eval{\isachardot}{\kern0pt}gzv}\ \isavar{mem}\ \isavar{memp}\ \isavar{mpair}\ \isavar{muni}\ \isavar{mpow}\ \isavar{mrep}\ \isavar{msep}\ \isavar{momg}\ \isavar{mch}\ \isavar{{\isasymrho}}\ \isavar{t}\ \isavar{r}\ {\isasymLongrightarrow}\ {\isacharparenleft}{\kern0pt}{\isasymforall}\isabound{r{\isacharprime}{\kern0pt}}{\isachardot}{\kern0pt}\ \isaconst{gzf{\isacharunderscore}{\kern0pt}eval{\isachardot}{\kern0pt}gzv}\ \isavar{mem}\ \isavar{memp}\ \isavar{mpair}\ \isavar{muni}\ \isavar{mpow}\ \isavar{mrep}\ \isavar{msep}\ \isavar{momg}\ \isavar{mch}\ \isavar{{\isasymrho}}\ \isavar{t}\ \isabound{r{\isacharprime}{\kern0pt}}\ {\isasymlongrightarrow}\ \isabound{r{\isacharprime}{\kern0pt}}\ {\isacharequal}{\kern0pt}\ \isavar{r}{\isacharparenright}{\kern0pt}\ {\isasymand}\ {\isacharparenleft}{\kern0pt}{\isasymforall}\isabound{w}{\isachardot}{\kern0pt}\ {\isasymnot}\ \isaconst{gzf{\isacharunderscore}{\kern0pt}eval{\isachardot}{\kern0pt}gzh}\ \isavar{mem}\ \isavar{memp}\ \isavar{mpair}\ \isavar{muni}\ \isavar{mpow}\ \isavar{mrep}\ \isavar{msep}\ \isavar{momg}\ \isavar{mch}\ \isavar{{\isasymrho}}\ \isavar{t}\ \isabound{w}{\isacharparenright}{\kern0pt}}%
}%
\SNIP{Hybrids-Paper-Statements:thm:gz-sep-val+3-0}{%
\isakeywordONE{thm}\isamarkupfalse%
\ gz{\isacharunderscore}{\kern0pt}sep{\isacharunderscore}{\kern0pt}val%
\isanewline%
}%
\SNIP{Hybrids-Paper-Statements:thm:gz-sep-val+3-1}{%
\isa{{\isasymlbrakk}\isaconst{gzf{\isacharunderscore}{\kern0pt}eval{\isachardot}{\kern0pt}gzv}\ \isavar{mem}\ \isavar{memp}\ \isavar{mpair}\ \isavar{muni}\ \isavar{mpow}\ \isavar{mrep}\ \isavar{msep}\ \isavar{momg}\ \isavar{mch}\ \isavar{{\isasymrho}}\ \isavar{a}\ {\isacharparenleft}{\kern0pt}\isaconst{VS}\ \isavar{A}{\isacharparenright}{\kern0pt}{\isacharsemicolon}{\kern0pt}\ \isaconst{gzf{\isacharunderscore}{\kern0pt}eval{\isachardot}{\kern0pt}gzv}\ \isavar{mem}\ \isavar{memp}\ \isavar{mpair}\ \isavar{muni}\ \isavar{mpow}\ \isavar{mrep}\ \isavar{msep}\ \isavar{momg}\ \isavar{mch}\ \isavar{{\isasymrho}}\ {\isacharparenleft}{\kern0pt}\isaconst{gset{\isacharunderscore}{\kern0pt}ops{\isachardot}{\kern0pt}sBall}\ \isaconst{gzMem}\ \isaconst{gzAll}\ \isavar{a}\ {\isacharparenleft}{\kern0pt}\isactrlbold {\isasymlambda}{\isacharparenleft}{\kern0pt}{\isacharparenleft}{\kern0pt}{\isasymupharpoonleft}\isavar{f}{\isacharparenright}{\kern0pt}\ \isactrlbold {\isasymcdot}\ \isactrlbold v\isactrlsub {\isadigit{0}}\ \isactrlbold B{\isacharparenright}{\kern0pt}{\isacharparenright}{\kern0pt}{\isacharparenright}{\kern0pt}\ {\isacharparenleft}{\kern0pt}\isaconst{VN}\ {\isasymlbrace}\isaconst{True}{\isasymrbrace}{\isacharparenright}{\kern0pt}{\isasymrbrakk}\ {\isasymLongrightarrow}\ \isaconst{gzf{\isacharunderscore}{\kern0pt}eval{\isachardot}{\kern0pt}gzv}\ \isavar{mem}\ \isavar{memp}\ \isavar{mpair}\ \isavar{muni}\ \isavar{mpow}\ \isavar{mrep}\ \isavar{msep}\ \isavar{momg}\ \isavar{mch}\ \isavar{{\isasymrho}}\ {\isacharparenleft}{\kern0pt}\isaconst{gzSep}\ \isavar{a}\ \isavar{f}{\isacharparenright}{\kern0pt}\ {\isacharparenleft}{\kern0pt}\isaconst{VS}\ {\isacharparenleft}{\kern0pt}\isavar{msep}\ \isavar{A}\ {\isacharparenleft}{\kern0pt}\isaconst{gzf{\isacharunderscore}{\kern0pt}eval{\isachardot}{\kern0pt}gzSepP}\ \isavar{mem}\ \isavar{memp}\ \isavar{mpair}\ \isavar{muni}\ \isavar{mpow}\ \isavar{mrep}\ \isavar{msep}\ \isavar{momg}\ \isavar{mch}\ \isavar{{\isasymrho}}\ \isavar{A}\ \isavar{f}{\isacharparenright}{\kern0pt}{\isacharparenright}{\kern0pt}{\isacharparenright}{\kern0pt}}%
}%
\SNIP{Hybrids-Paper-Statements:thm:gz-sig-model+3-0}{%
\isakeywordONE{thm}\isamarkupfalse%
\ gz{\isacharunderscore}{\kern0pt}sig{\isacharunderscore}{\kern0pt}model%
\isanewline%
}%
\SNIP{Hybrids-Paper-Statements:thm:gz-sig-model+3-1}{%
\isa{\isaconst{sig{\isacharunderscore}{\kern0pt}model}\ {\isacharparenleft}{\kern0pt}\isaconst{wftx}\ \isaconst{gzE}{\isacharparenright}{\kern0pt}\ {\isacharparenleft}{\kern0pt}\isaconst{hstepx}\ \isaconst{gzE}{\isacharparenright}{\kern0pt}\ {\isacharparenleft}{\kern0pt}\isaconst{gzf{\isacharunderscore}{\kern0pt}eval{\isachardot}{\kern0pt}gzM}\ \isavar{mem}\ \isavar{memp}\ \isavar{mpair}\ \isavar{muni}\ \isavar{mpow}\ \isavar{mrep}\ \isavar{msep}\ \isavar{momg}\ \isavar{mch}{\isacharparenright}{\kern0pt}}%
}%
\SNIP{Hybrids-Paper-Statements:thm:gz-wmodel-core-of+3-0}{%
\isakeywordONE{thm}\isamarkupfalse%
\ gz{\isacharunderscore}{\kern0pt}wmodel{\isacharunderscore}{\kern0pt}core{\isacharunderscore}{\kern0pt}of%
\isanewline%
}%
\SNIP{Hybrids-Paper-Statements:thm:gz-wmodel-core-of+3-1}{%
\isa{\isaconst{zf{\isacharunderscore}{\kern0pt}model{\isacharunderscore}{\kern0pt}core}\ \isavar{mem}\ \isavar{memp}\ \isavar{mpair}\ \isavar{muni}\ \isavar{mpow}\ \isavar{mrep}\ \isavar{msep}\ \isavar{mch}\ {\isasymLongrightarrow}\ \isaconst{gz{\isacharunderscore}{\kern0pt}wmodel{\isacharunderscore}{\kern0pt}core}\ \isavar{mem}\ \isavar{memp}\ \isavar{mpair}\ \isavar{muni}\ \isavar{mpow}\ \isavar{mrep}\ \isavar{msep}\ \isavar{momg}\ \isavar{mch}}%
}%
\SNIP{Hybrids-Paper-Statements:thm:gz-wmodel-parts+3-0}{%
\isakeywordONE{thm}\isamarkupfalse%
\ gz{\isacharunderscore}{\kern0pt}wmodel{\isacharunderscore}{\kern0pt}parts%
\isanewline%
}%
\SNIP{Hybrids-Paper-Statements:thm:gz-wmodel-parts+3-1}{%
\isa{\isaconst{gz{\isacharunderscore}{\kern0pt}wmodel}\ \isavar{mem}\ \isavar{memp}\ \isavar{mpair}\ \isavar{muni}\ \isavar{mpow}\ \isavar{mrep}\ \isavar{msep}\ \isavar{momg}\ \isavar{mch}\ {\isasymLongrightarrow}\ \isaconst{gz{\isacharunderscore}{\kern0pt}wmodel{\isacharunderscore}{\kern0pt}core}\ \isavar{mem}\ \isavar{memp}\ \isavar{mpair}\ \isavar{muni}\ \isavar{mpow}\ \isavar{mrep}\ \isavar{msep}\ \isavar{momg}\ \isavar{mch}\isasep\isanewline%
}%
\SNIP{Hybrids-Paper-Statements:thm:gz-wmodel-parts+3-2}{%
\isaconst{gz{\isacharunderscore}{\kern0pt}wmodel}\ \isavar{mem}\ \isavar{memp}\ \isavar{mpair}\ \isavar{muni}\ \isavar{mpow}\ \isavar{mrep}\ \isavar{msep}\ \isavar{momg}\ \isavar{mch}\ {\isasymLongrightarrow}\ \isaconst{zm{\isacharunderscore}{\kern0pt}inf}\ \isavar{mem}\ \isavar{memp}\ \isavar{mpair}\ \isavar{muni}\ \isavar{momg}}%
}%
\SNIP{Hybrids-Paper-Statements:thm:gzf-ent-gzJW-fin+3-0}{%
\isakeywordONE{thm}\isamarkupfalse%
\ gzf{\isacharunderscore}{\kern0pt}ent{\isacharunderscore}{\kern0pt}gzJW{\isacharunderscore}{\kern0pt}fin%
\isanewline%
}%
\SNIP{Hybrids-Paper-Statements:thm:gzf-ent-gzJW-fin+3-1}{%
\isa{{\isasymlbrakk}\isaconst{zf{\isacharunderscore}{\kern0pt}model{\isacharunderscore}{\kern0pt}core}\ \isavar{mem}\ \isavar{memp}\ \isavar{mpair}\ \isavar{muni}\ \isavar{mpow}\ \isavar{mrep}\ \isavar{msep}\ \isavar{mch}{\isacharsemicolon}{\kern0pt}\ \isaconst{PInf}\ {\isasymnotin}\ \isavar{gp}{\isacharsemicolon}{\kern0pt}\ \isaconst{gzf{\isacharunderscore}{\kern0pt}ent}\ \isavar{gp}\ \isavar{{\isasymGamma}}\ \isavar{c}{\isasymrbrakk}\ {\isasymLongrightarrow}\ \isaconst{gzf{\isacharunderscore}{\kern0pt}eval{\isachardot}{\kern0pt}gzJW}\ \isavar{mem}\ \isavar{memp}\ \isavar{mpair}\ \isavar{muni}\ \isavar{mpow}\ \isavar{mrep}\ \isavar{msep}\ \isavar{momg}\ \isavar{mch}\ \isavar{{\isasymGamma}}\ \isavar{c}}%
}%
\SNIP{Hybrids-Paper-Statements:thm:gzf-ent-gzJW-fin-w+3-0}{%
\isakeywordONE{thm}\isamarkupfalse%
\ gzf{\isacharunderscore}{\kern0pt}ent{\isacharunderscore}{\kern0pt}gzJW{\isacharunderscore}{\kern0pt}fin{\isacharunderscore}{\kern0pt}w%
\isanewline%
}%
\SNIP{Hybrids-Paper-Statements:thm:gzf-ent-gzJW-fin-w+3-1}{%
\isa{{\isasymlbrakk}\isaconst{gz{\isacharunderscore}{\kern0pt}wmodel{\isacharunderscore}{\kern0pt}core}\ \isavar{mem}\ \isavar{memp}\ \isavar{mpair}\ \isavar{muni}\ \isavar{mpow}\ \isavar{mrep}\ \isavar{msep}\ \isavar{momg}\ \isavar{mch}{\isacharsemicolon}{\kern0pt}\ \isaconst{PInf}\ {\isasymnotin}\ \isavar{gp}{\isacharsemicolon}{\kern0pt}\ \isaconst{gzf{\isacharunderscore}{\kern0pt}ent}\ \isavar{gp}\ \isavar{{\isasymGamma}}\ \isavar{c}{\isasymrbrakk}\ {\isasymLongrightarrow}\ \isaconst{gzf{\isacharunderscore}{\kern0pt}eval{\isachardot}{\kern0pt}gzJW}\ \isavar{mem}\ \isavar{memp}\ \isavar{mpair}\ \isavar{muni}\ \isavar{mpow}\ \isavar{mrep}\ \isavar{msep}\ \isavar{momg}\ \isavar{mch}\ \isavar{{\isasymGamma}}\ \isavar{c}}%
}%
\SNIP{Hybrids-Paper-Statements:thm:gzf-ent-gzJW-w+3-0}{%
\isakeywordONE{thm}\isamarkupfalse%
\ gzf{\isacharunderscore}{\kern0pt}ent{\isacharunderscore}{\kern0pt}gzJW{\isacharunderscore}{\kern0pt}w%
\isanewline%
}%
\SNIP{Hybrids-Paper-Statements:thm:gzf-ent-gzJW-w+3-1}{%
\isa{{\isasymlbrakk}\isaconst{gz{\isacharunderscore}{\kern0pt}wmodel}\ \isavar{mem}\ \isavar{memp}\ \isavar{mpair}\ \isavar{muni}\ \isavar{mpow}\ \isavar{mrep}\ \isavar{msep}\ \isavar{momg}\ \isavar{mch}{\isacharsemicolon}{\kern0pt}\ \isaconst{gzf{\isacharunderscore}{\kern0pt}ent}\ \isavar{gp}\ \isavar{{\isasymGamma}}\ \isavar{c}{\isasymrbrakk}\ {\isasymLongrightarrow}\ \isaconst{gzf{\isacharunderscore}{\kern0pt}eval{\isachardot}{\kern0pt}gzJW}\ \isavar{mem}\ \isavar{memp}\ \isavar{mpair}\ \isavar{muni}\ \isavar{mpow}\ \isavar{mrep}\ \isavar{msep}\ \isavar{momg}\ \isavar{mch}\ \isavar{{\isasymGamma}}\ \isavar{c}}%
}%
\SNIP{Hybrids-Paper-Statements:thm:gzf-sound-w+3-0}{%
\isakeywordONE{thm}\isamarkupfalse%
\ gzf{\isacharunderscore}{\kern0pt}sound{\isacharunderscore}{\kern0pt}w%
\isanewline%
}%
\SNIP{Hybrids-Paper-Statements:thm:gzf-sound-w+3-1}{%
\isa{\isaconst{gz{\isacharunderscore}{\kern0pt}wmodel}\ \isavar{mem}\ \isavar{memp}\ \isavar{mpair}\ \isavar{muni}\ \isavar{mpow}\ \isavar{mrep}\ \isavar{msep}\ \isavar{momg}\ \isavar{mch}\ {\isasymLongrightarrow}\ {\isasymnot}\ \isaconst{gzf{\isacharunderscore}{\kern0pt}ent}\ \isavar{gp}\ {\isacharbraceleft}{\kern0pt}{\isacharbar}{\kern0pt}{\isacharbar}{\kern0pt}{\isacharbraceright}{\kern0pt}\ {\isacharparenleft}{\kern0pt}\isactrlbold {\isadigit{0}}\ \isactrlbold {\isacharequal}{\kern0pt}\ \isactrlbold {\isadigit{1}}{\isacharparenright}{\kern0pt}}%
}%
\SNIP{Hybrids-Paper-Statements:thm:gzv-unique+2-0}{%
\isakeywordONE{thm}\isamarkupfalse%
\ gzv{\isacharunderscore}{\kern0pt}unique%
\isanewline%
}%
\SNIP{Hybrids-Paper-Statements:thm:gzv-unique+2-1}{%
\isa{{\isasymlbrakk}\isaconst{gzf{\isacharunderscore}{\kern0pt}eval{\isachardot}{\kern0pt}gzv}\ \isavar{mem}\ \isavar{memp}\ \isavar{mpair}\ \isavar{muni}\ \isavar{mpow}\ \isavar{mrep}\ \isavar{msep}\ \isavar{momg}\ \isavar{mch}\ \isavar{{\isasymrho}}\ \isavar{t}\ \isavar{r}{\isacharsemicolon}{\kern0pt}\ \isaconst{gzf{\isacharunderscore}{\kern0pt}eval{\isachardot}{\kern0pt}gzv}\ \isavar{mem}\ \isavar{memp}\ \isavar{mpair}\ \isavar{muni}\ \isavar{mpow}\ \isavar{mrep}\ \isavar{msep}\ \isavar{momg}\ \isavar{mch}\ \isavar{{\isasymrho}}\ \isavar{t}\ \isavar{r{\isacharprime}{\kern0pt}}{\isasymrbrakk}\ {\isasymLongrightarrow}\ \isavar{r{\isacharprime}{\kern0pt}}\ {\isacharequal}{\kern0pt}\ \isavar{r}}%
}%
\SNIP{Hybrids-Paper-Statements:thm:gzw-ch-of+3-0}{%
\isakeywordONE{thm}\isamarkupfalse%
\ gzw{\isacharunderscore}{\kern0pt}ch{\isacharunderscore}{\kern0pt}of%
\isanewline%
}%
\SNIP{Hybrids-Paper-Statements:thm:gzw-ch-of+3-1}{%
\isa{\isaconst{zm{\isacharunderscore}{\kern0pt}choice}\ \isavar{mch}\ {\isasymLongrightarrow}\ \isaconst{gzw{\isacharunderscore}{\kern0pt}ch}\ \isavar{mem}\ \isavar{memp}\ \isavar{mpair}\ \isavar{muni}\ \isavar{mpow}\ \isavar{mrep}\ \isavar{msep}\ \isavar{momg}\ \isavar{mch}}%
}%
\SNIP{Hybrids-Paper-Statements:thm:gzw-found-dec-of+3-0}{%
\isakeywordONE{thm}\isamarkupfalse%
\ gzw{\isacharunderscore}{\kern0pt}found{\isacharunderscore}{\kern0pt}dec{\isacharunderscore}{\kern0pt}of%
\isanewline%
}%
\SNIP{Hybrids-Paper-Statements:thm:gzw-found-dec-of+3-1}{%
\isa{\isaconst{zm{\isacharunderscore}{\kern0pt}base}\ \isavar{mem}\ {\isasymLongrightarrow}\ \isaconst{gzw{\isacharunderscore}{\kern0pt}found{\isacharunderscore}{\kern0pt}dec}\ \isavar{mem}\ \isavar{memp}\ \isavar{mpair}\ \isavar{muni}\ \isavar{mpow}\ \isavar{mrep}\ \isavar{msep}\ \isavar{momg}\ \isavar{mch}}%
}%
\SNIP{Hybrids-Paper-Statements:thm:gzw-found-of+3-0}{%
\isakeywordONE{thm}\isamarkupfalse%
\ gzw{\isacharunderscore}{\kern0pt}found{\isacharunderscore}{\kern0pt}of%
\isanewline%
}%
\SNIP{Hybrids-Paper-Statements:thm:gzw-found-of+3-1}{%
\isa{\isaconst{zm{\isacharunderscore}{\kern0pt}base}\ \isavar{mem}\ {\isasymLongrightarrow}\ \isaconst{gzw{\isacharunderscore}{\kern0pt}found}\ \isavar{mem}\ \isavar{memp}\ \isavar{mpair}\ \isavar{muni}\ \isavar{mpow}\ \isavar{mrep}\ \isavar{msep}\ \isavar{momg}\ \isavar{mch}}%
}%
\SNIP{Hybrids-Paper-Statements:thm:gzw-rep-of+3-0}{%
\isakeywordONE{thm}\isamarkupfalse%
\ gzw{\isacharunderscore}{\kern0pt}rep{\isacharunderscore}{\kern0pt}of%
\isanewline%
}%
\SNIP{Hybrids-Paper-Statements:thm:gzw-rep-of+3-1}{%
\isa{\isaconst{zm{\isacharunderscore}{\kern0pt}rep}\ \isavar{mem}\ \isavar{mrep}\ {\isasymLongrightarrow}\ \isaconst{gzw{\isacharunderscore}{\kern0pt}rep}\ \isavar{mem}\ \isavar{memp}\ \isavar{mpair}\ \isavar{muni}\ \isavar{mpow}\ \isavar{mrep}\ \isavar{msep}\ \isavar{momg}\ \isavar{mch}}%
}%
\SNIP{Hybrids-Paper-Statements:thm:gzw-sep-of+3-0}{%
\isakeywordONE{thm}\isamarkupfalse%
\ gzw{\isacharunderscore}{\kern0pt}sep{\isacharunderscore}{\kern0pt}of%
\isanewline%
}%
\SNIP{Hybrids-Paper-Statements:thm:gzw-sep-of+3-1}{%
\isa{\isaconst{zm{\isacharunderscore}{\kern0pt}sep}\ \isavar{mem}\ \isavar{msep}\ {\isasymLongrightarrow}\ \isaconst{gzw{\isacharunderscore}{\kern0pt}sep}\ \isavar{mem}\ \isavar{memp}\ \isavar{mpair}\ \isavar{muni}\ \isavar{mpow}\ \isavar{mrep}\ \isavar{msep}\ \isavar{momg}\ \isavar{mch}}%
}%
\SNIP{Hybrids-Paper-Statements:context:gz-lfp+1-0}{%
\isakeywordONE{context}\isamarkupfalse%
\ gz{\isacharunderscore}{\kern0pt}lfp%
}%
\SNIP{Hybrids-Paper-Statements:thm:gz-least-h+1-0}{%
\isakeywordONE{thm}\isamarkupfalse%
\ gz{\isacharunderscore}{\kern0pt}least{\isacharunderscore}{\kern0pt}h%
\isanewline%
}%
\SNIP{Hybrids-Paper-Statements:thm:gz-least-h+1-1}{%
\isa{{\isasymlbrakk}\isaconst{gz{\isacharunderscore}{\kern0pt}lfp}\ \isavar{mem}\ \isavar{memp}\ \isavar{mpair}\ \isavar{muni}\ \isavar{mpow}\ \isavar{mrep}\ \isavar{msep}\ \isavar{momg}\ \isavar{mch}\ \isavar{gzh}\ \isavar{gzv}{\isacharsemicolon}{\kern0pt}\ {\isasymAnd}\isabound{{\isasymrho}}\ \isabound{t}\ \isabound{w}{\isachardot}{\kern0pt}\ \isaconst{gzf{\isacharunderscore}{\kern0pt}frm{\isachardot}{\kern0pt}gzOpH}\ \isavar{H}\ \isavar{V}\ \isabound{{\isasymrho}}\ \isabound{t}\ \isabound{w}\ {\isasymLongrightarrow}\ \isavar{H}\ \isabound{{\isasymrho}}\ \isabound{t}\ \isabound{w}{\isacharsemicolon}{\kern0pt}\ {\isasymAnd}\isabound{{\isasymrho}}\ \isabound{t}\ \isabound{r}{\isachardot}{\kern0pt}\ \isaconst{gzf{\isacharunderscore}{\kern0pt}frm{\isachardot}{\kern0pt}gzOpV}\ \isavar{mem}\ \isavar{memp}\ \isavar{mpair}\ \isavar{muni}\ \isavar{mpow}\ \isavar{mrep}\ \isavar{msep}\ \isavar{momg}\ \isavar{mch}\ \isavar{H}\ \isavar{V}\ \isabound{{\isasymrho}}\ \isabound{t}\ \isabound{r}\ {\isasymLongrightarrow}\ \isavar{V}\ \isabound{{\isasymrho}}\ \isabound{t}\ \isabound{r}{\isacharsemicolon}{\kern0pt}\ \isavar{gzh}\ \isavar{{\isasymrho}}\ \isavar{t}\ \isavar{w}{\isasymrbrakk}\ {\isasymLongrightarrow}\ \isavar{H}\ \isavar{{\isasymrho}}\ \isavar{t}\ \isavar{w}}%
}%
\SNIP{Hybrids-Paper-Statements:thm:gz-least-v+1-0}{%
\isakeywordONE{thm}\isamarkupfalse%
\ gz{\isacharunderscore}{\kern0pt}least{\isacharunderscore}{\kern0pt}v%
\isanewline%
}%
\SNIP{Hybrids-Paper-Statements:thm:gz-least-v+1-1}{%
\isa{{\isasymlbrakk}\isaconst{gz{\isacharunderscore}{\kern0pt}lfp}\ \isavar{mem}\ \isavar{memp}\ \isavar{mpair}\ \isavar{muni}\ \isavar{mpow}\ \isavar{mrep}\ \isavar{msep}\ \isavar{momg}\ \isavar{mch}\ \isavar{gzh}\ \isavar{gzv}{\isacharsemicolon}{\kern0pt}\ {\isasymAnd}\isabound{{\isasymrho}}\ \isabound{t}\ \isabound{w}{\isachardot}{\kern0pt}\ \isaconst{gzf{\isacharunderscore}{\kern0pt}frm{\isachardot}{\kern0pt}gzOpH}\ \isavar{H}\ \isavar{V}\ \isabound{{\isasymrho}}\ \isabound{t}\ \isabound{w}\ {\isasymLongrightarrow}\ \isavar{H}\ \isabound{{\isasymrho}}\ \isabound{t}\ \isabound{w}{\isacharsemicolon}{\kern0pt}\ {\isasymAnd}\isabound{{\isasymrho}}\ \isabound{t}\ \isabound{r}{\isachardot}{\kern0pt}\ \isaconst{gzf{\isacharunderscore}{\kern0pt}frm{\isachardot}{\kern0pt}gzOpV}\ \isavar{mem}\ \isavar{memp}\ \isavar{mpair}\ \isavar{muni}\ \isavar{mpow}\ \isavar{mrep}\ \isavar{msep}\ \isavar{momg}\ \isavar{mch}\ \isavar{H}\ \isavar{V}\ \isabound{{\isasymrho}}\ \isabound{t}\ \isabound{r}\ {\isasymLongrightarrow}\ \isavar{V}\ \isabound{{\isasymrho}}\ \isabound{t}\ \isabound{r}{\isacharsemicolon}{\kern0pt}\ \isavar{gzv}\ \isavar{{\isasymrho}}\ \isavar{t}\ \isavar{r}{\isasymrbrakk}\ {\isasymLongrightarrow}\ \isavar{V}\ \isavar{{\isasymrho}}\ \isavar{t}\ \isavar{r}}%
}%
\SNIP{Hybrids-Paper-Statements:context:gsetW-sep+1-0}{%
\isakeywordONE{context}\isamarkupfalse%
\ gsetW{\isacharunderscore}{\kern0pt}sep%
}%
\SNIP{Hybrids-Paper-Statements:thm:gz-sep-inst-dec+1-0}{%
\isakeywordONE{thm}\isamarkupfalse%
\ gz{\isacharunderscore}{\kern0pt}sep{\isacharunderscore}{\kern0pt}inst{\isacharunderscore}{\kern0pt}dec%
\isanewline%
}%
\SNIP{Hybrids-Paper-Statements:thm:gz-sep-inst-dec+1-1}{%
\isa{{\isasymlbrakk}\isaconst{gsetW{\isacharunderscore}{\kern0pt}sep}\ \isavar{sS}\ \isavar{sEq}\ \isavar{sMem}\ \isavar{sAll}\ \isavar{W}\ \isavar{HS}\ \isavar{ent}\ \isavar{sSep}{\isacharsemicolon}{\kern0pt}\ \isaconst{wfcW}\ \isavar{W}\ \isavar{{\isasymDelta}}{\isacharsemicolon}{\kern0pt}\ \isavar{W}\ \isavar{{\isasympsi}}{\isacharsemicolon}{\kern0pt}\ {\isasymAnd}\isabound{i}{\isachardot}{\kern0pt}\ \isabound{i}\ {\isacharless}{\kern0pt}\ \isavar{k}\ {\isasymLongrightarrow}\ \isavar{ent}\ \isavar{{\isasymDelta}}\ {\isacharparenleft}{\kern0pt}\isavar{sS}\ {\isacharparenleft}{\kern0pt}\isaconst{trmVar}\ \isabound{i}{\isacharparenright}{\kern0pt}{\isacharparenright}{\kern0pt}{\isacharsemicolon}{\kern0pt}\ {\isasymAnd}\isabound{{\isasymDelta}{\isacharprime}{\kern0pt}}\ \isabound{x}{\isachardot}{\kern0pt}\ {\isasymlbrakk}\isaconst{wfcW}\ \isavar{W}\ \isabound{{\isasymDelta}{\isacharprime}{\kern0pt}}{\isacharsemicolon}{\kern0pt}\ {\isasymAnd}\isabound{i}{\isachardot}{\kern0pt}\ \isabound{i}\ {\isacharless}{\kern0pt}\ \isavar{k}\ {\isasymLongrightarrow}\ \isavar{ent}\ \isabound{{\isasymDelta}{\isacharprime}{\kern0pt}}\ {\isacharparenleft}{\kern0pt}\isavar{sS}\ {\isacharparenleft}{\kern0pt}\isaconst{trmVar}\ \isabound{i}{\isacharparenright}{\kern0pt}{\isacharparenright}{\kern0pt}{\isacharsemicolon}{\kern0pt}\ \isavar{ent}\ \isabound{{\isasymDelta}{\isacharprime}{\kern0pt}}\ {\isacharparenleft}{\kern0pt}\isavar{sS}\ \isabound{x}{\isacharparenright}{\kern0pt}{\isasymrbrakk}\ {\isasymLongrightarrow}\ \isavar{ent}\ \isabound{{\isasymDelta}{\isacharprime}{\kern0pt}}\ {\isacharparenleft}{\kern0pt}\isaconst{gzms}\ {\isacharbrackleft}{\kern0pt}\isabound{x}{\isacharbrackright}{\kern0pt}\ {\isasymdownharpoonleft}\ \isavar{{\isasympsi}}\ \isactrlbold B{\isacharparenright}{\kern0pt}{\isasymrbrakk}\ {\isasymLongrightarrow}\ \isavar{ent}\ \isavar{{\isasymDelta}}\ {\isacharparenleft}{\kern0pt}\isaconst{gset{\isacharunderscore}{\kern0pt}ops{\isachardot}{\kern0pt}gz{\isacharunderscore}{\kern0pt}sep{\isacharunderscore}{\kern0pt}tau}\ \isavar{sMem}\ \isavar{sAll}\ \isavar{{\isasympsi}}{\isacharparenright}{\kern0pt}}%
}%
\SNIP{Hybrids-Paper-Statements:thm:gs-sep-S+2-0}{%
\isakeywordONE{thm}\isamarkupfalse%
\ gs{\isacharunderscore}{\kern0pt}sep{\isacharunderscore}{\kern0pt}S%
\isanewline%
}%
\SNIP{Hybrids-Paper-Statements:thm:gs-sep-S+2-1}{%
\isa{{\isasymlbrakk}\isaconst{gsetW{\isacharunderscore}{\kern0pt}sep}\ \isavar{sS}\ \isavar{sEq}\ \isavar{sMem}\ \isavar{sAll}\ \isavar{W}\ \isavar{HS}\ \isavar{ent}\ \isavar{sSep}{\isacharsemicolon}{\kern0pt}\ \isavar{ent}\ \isavar{{\isasymGamma}}\ {\isacharparenleft}{\kern0pt}\isavar{sS}\ \isavar{a}{\isacharparenright}{\kern0pt}{\isacharsemicolon}{\kern0pt}\ \isavar{ent}\ \isavar{{\isasymGamma}}\ {\isacharparenleft}{\kern0pt}\isaconst{gset{\isacharunderscore}{\kern0pt}ops{\isachardot}{\kern0pt}sBall}\ \isavar{sMem}\ \isavar{sAll}\ \isavar{a}\ {\isacharparenleft}{\kern0pt}\isactrlbold {\isasymlambda}{\isacharparenleft}{\kern0pt}{\isacharparenleft}{\kern0pt}{\isasymupharpoonleft}\isavar{f}{\isacharparenright}{\kern0pt}\ \isactrlbold {\isasymcdot}\ \isactrlbold v\isactrlsub {\isadigit{0}}\ \isactrlbold B{\isacharparenright}{\kern0pt}{\isacharparenright}{\kern0pt}{\isacharparenright}{\kern0pt}{\isasymrbrakk}\ {\isasymLongrightarrow}\ \isavar{ent}\ \isavar{{\isasymGamma}}\ {\isacharparenleft}{\kern0pt}\isavar{sS}\ {\isacharparenleft}{\kern0pt}\isavar{sSep}\ \isavar{a}\ \isavar{f}{\isacharparenright}{\kern0pt}{\isacharparenright}{\kern0pt}}%
}%
\SNIP{Hybrids-Paper-Statements:context:gzfW-hf+1-0}{%
\isakeywordONE{context}\isamarkupfalse%
\ gzfW{\isacharunderscore}{\kern0pt}hf%
}%
\SNIP{Hybrids-Paper-Statements:thm:gz-zf-embed-noinf+1-0}{%
\isakeywordONE{thm}\isamarkupfalse%
\ gz{\isacharunderscore}{\kern0pt}zf{\isacharunderscore}{\kern0pt}embed{\isacharunderscore}{\kern0pt}noinf%
\isanewline%
}%
\SNIP{Hybrids-Paper-Statements:thm:gz-zf-embed-noinf+1-1}{%
\isa{{\isasymlbrakk}\isaconst{gzfW{\isacharunderscore}{\kern0pt}hf}\ \isavar{sS}\ \isavar{sEq}\ \isavar{sMem}\ \isavar{sAll}\ \isavar{W}\ \isavar{HS}\ \isavar{ent}\ \isavar{sEmp}\ \isavar{sPair}\ \isavar{sUni}\ \isavar{sPow}\ \isavar{sSep}\ \isavar{sRep}\ \isavar{sCh}{\isacharsemicolon}{\kern0pt}\ \isaconst{prf{\isacharunderscore}{\kern0pt}derives{\isachardot}{\kern0pt}valid}\ {\isacharparenleft}{\kern0pt}\isaconst{gz{\isacharunderscore}{\kern0pt}zder}\ {\isacharparenleft}{\kern0pt}{\isasymlambda}{\isacharunderscore}{\kern0pt}{\isachardot}{\kern0pt}\ \isaconst{True}{\isacharparenright}{\kern0pt}\ {\isacharparenleft}{\kern0pt}{\isasymlambda}\isabound{c}{\isachardot}{\kern0pt}\ \isabound{c}\ {\isasymnoteq}\ \isaconst{zf{\isacharunderscore}{\kern0pt}syntax{\isachardot}{\kern0pt}zf{\isacharunderscore}{\kern0pt}inf}\ {\isasymlbrace}\isaconst{roNot}{\isasymrbrace}\ {\isasymlbrace}\isaconst{roOr}{\isasymrbrace}\ {\isasymlbrace}\isaconst{roEq}{\isasymrbrace}\ {\isadigit{1}}{\isadigit{0}}\ {\isadigit{1}}{\isadigit{1}}{\isacharparenright}{\kern0pt}\ \isavar{wac}{\isacharparenright}{\kern0pt}\ \isavar{P}{\isacharsemicolon}{\kern0pt}\ \isaconst{zf{\isacharunderscore}{\kern0pt}syntax{\isachardot}{\kern0pt}zz{\isacharunderscore}{\kern0pt}zwf{\isacharunderscore}{\kern0pt}prf}\ {\isasymlbrace}\isaconst{roNot}{\isasymrbrace}\ {\isasymlbrace}\isaconst{roOr}{\isasymrbrace}\ {\isasymlbrace}\isaconst{roEq}{\isasymrbrace}\ {\isadigit{1}}{\isadigit{0}}\ {\isadigit{1}}{\isadigit{1}}\ \isavar{P}{\isacharsemicolon}{\kern0pt}\ \isavar{P}\ {\isasymC}{\isasymlbrakk}\isavar{{\isasymGamma}}\ {\isasymturnstile}\ \isavar{c}{\isasymrbrakk}{\isasymrbrakk}\ {\isasymLongrightarrow}\ \isaconst{gsetW{\isachardot}{\kern0pt}gz{\isacharunderscore}{\kern0pt}J}\ \isavar{sS}\ \isavar{sEq}\ \isavar{sMem}\ \isavar{sAll}\ \isavar{ent}\ \isavar{{\isasymGamma}}\ \isavar{c}}%
}%
\SNIP{Hybrids-Paper-Statements:context:gzaW-ac+1-0}{%
\isakeywordONE{context}\isamarkupfalse%
\ gzaW{\isacharunderscore}{\kern0pt}ac%
}%
\SNIP{Hybrids-Paper-Statements:thm:gza-ac-concl+1-0}{%
\isakeywordONE{thm}\isamarkupfalse%
\ gza{\isacharunderscore}{\kern0pt}ac{\isacharunderscore}{\kern0pt}concl%
\isanewline%
}%
\SNIP{Hybrids-Paper-Statements:thm:gza-ac-concl+1-1}{%
\isa{{\isasymlbrakk}\isaconst{gzaW{\isacharunderscore}{\kern0pt}ac}\ \isavar{sS}\ \isavar{sEq}\ \isavar{sMem}\ \isavar{sAll}\ \isavar{W}\ \isavar{HS}\ \isavar{ent}\ \isavar{sEmp}\ \isavar{sRep}\ \isavar{sCh}{\isacharsemicolon}{\kern0pt}\ \isaconst{wfcW}\ \isavar{W}\ \isavar{{\isasymDelta}}{\isacharsemicolon}{\kern0pt}\ \isavar{ent}\ \isavar{{\isasymDelta}}\ {\isacharparenleft}{\kern0pt}\isavar{sS}\ \isavar{F}{\isacharparenright}{\kern0pt}{\isacharsemicolon}{\kern0pt}\ \isavar{ent}\ \isavar{{\isasymDelta}}\ {\isacharparenleft}{\kern0pt}\isaconst{gzms}\ {\isacharbrackleft}{\kern0pt}\isavar{F}{\isacharbrackright}{\kern0pt}\ {\isasymdownharpoonleft}\ \isaconst{gset{\isacharunderscore}{\kern0pt}ops{\isachardot}{\kern0pt}gzacH{\isadigit{1}}}\ \isavar{sMem}\ \isavar{sAll}{\isacharparenright}{\kern0pt}{\isacharsemicolon}{\kern0pt}\ \isavar{ent}\ \isavar{{\isasymDelta}}\ {\isacharparenleft}{\kern0pt}\isaconst{gzms}\ {\isacharbrackleft}{\kern0pt}\isavar{F}{\isacharbrackright}{\kern0pt}\ {\isasymdownharpoonleft}\ \isaconst{gset{\isacharunderscore}{\kern0pt}ops{\isachardot}{\kern0pt}gzacH{\isadigit{2}}}\ \isavar{sEq}\ \isavar{sMem}\ \isavar{sAll}{\isacharparenright}{\kern0pt}{\isasymrbrakk}\ {\isasymLongrightarrow}\ \isavar{ent}\ \isavar{{\isasymDelta}}\ {\isacharparenleft}{\kern0pt}\isaconst{gzms}\ {\isacharbrackleft}{\kern0pt}\isavar{F}{\isacharbrackright}{\kern0pt}\ {\isasymdownharpoonleft}\ \isaconst{gset{\isacharunderscore}{\kern0pt}ops{\isachardot}{\kern0pt}gzacC}\ \isavar{sEq}\ \isavar{sMem}\ \isavar{sAll}{\isacharparenright}{\kern0pt}}%
}%
\SNIP{Hybrids-Paper-Statements:thm:gza-rep-gate+1-0}{%
\isakeywordONE{thm}\isamarkupfalse%
\ gza{\isacharunderscore}{\kern0pt}rep{\isacharunderscore}{\kern0pt}gate%
\isanewline%
}%
\SNIP{Hybrids-Paper-Statements:thm:gza-rep-gate+1-1}{%
\isa{{\isasymlbrakk}\isaconst{gzaW{\isacharunderscore}{\kern0pt}ac}\ \isavar{sS}\ \isavar{sEq}\ \isavar{sMem}\ \isavar{sAll}\ \isavar{W}\ \isavar{HS}\ \isavar{ent}\ \isavar{sEmp}\ \isavar{sRep}\ \isavar{sCh}{\isacharsemicolon}{\kern0pt}\ \isaconst{wfcW}\ \isavar{W}\ \isavar{{\isasymDelta}}{\isacharsemicolon}{\kern0pt}\ \isavar{ent}\ \isavar{{\isasymDelta}}\ {\isacharparenleft}{\kern0pt}\isavar{sS}\ \isavar{F}{\isacharparenright}{\kern0pt}{\isacharsemicolon}{\kern0pt}\ \isavar{ent}\ \isavar{{\isasymDelta}}\ {\isacharparenleft}{\kern0pt}\isaconst{gzms}\ {\isacharbrackleft}{\kern0pt}\isavar{F}{\isacharbrackright}{\kern0pt}\ {\isasymdownharpoonleft}\ \isaconst{gset{\isacharunderscore}{\kern0pt}ops{\isachardot}{\kern0pt}gzacH{\isadigit{1}}}\ \isavar{sMem}\ \isavar{sAll}{\isacharparenright}{\kern0pt}{\isasymrbrakk}\ {\isasymLongrightarrow}\ \isavar{ent}\ \isavar{{\isasymDelta}}\ {\isacharparenleft}{\kern0pt}\isaconst{gset{\isacharunderscore}{\kern0pt}ops{\isachardot}{\kern0pt}sBall}\ \isavar{sMem}\ \isavar{sAll}\ \isavar{F}\ {\isacharparenleft}{\kern0pt}\isactrlbold {\isasymlambda}\isavar{sS}\ {\isacharparenleft}{\kern0pt}{\isacharparenleft}{\kern0pt}{\isasymupharpoonleft}\isaconst{gsetW{\isacharunderscore}{\kern0pt}choice{\isachardot}{\kern0pt}gzacF}\ \isavar{sMem}\ \isavar{sCh}{\isacharparenright}{\kern0pt}\ \isactrlbold {\isasymcdot}\ \isactrlbold v\isactrlsub {\isadigit{0}}{\isacharparenright}{\kern0pt}{\isacharparenright}{\kern0pt}{\isacharparenright}{\kern0pt}}%
}%
\SNIP{Hybrids-Paper-Statements:thm:gza-tv+1-0}{%
\isakeywordONE{thm}\isamarkupfalse%
\ gza{\isacharunderscore}{\kern0pt}tv%
\isanewline%
}%
\SNIP{Hybrids-Paper-Statements:thm:gza-tv+1-1}{%
\isa{{\isasymlbrakk}\isaconst{gzaW{\isacharunderscore}{\kern0pt}ac}\ \isavar{sS}\ \isavar{sEq}\ \isavar{sMem}\ \isavar{sAll}\ \isavar{W}\ \isavar{HS}\ \isavar{ent}\ \isavar{sEmp}\ \isavar{sRep}\ \isavar{sCh}{\isacharsemicolon}{\kern0pt}\ \isaconst{wfcW}\ \isavar{W}\ \isavar{{\isasymDelta}}{\isacharsemicolon}{\kern0pt}\ \isavar{ent}\ \isavar{{\isasymDelta}}\ {\isacharparenleft}{\kern0pt}\isavar{sS}\ \isavar{F}{\isacharparenright}{\kern0pt}{\isacharsemicolon}{\kern0pt}\ \isavar{ent}\ \isavar{{\isasymDelta}}\ {\isacharparenleft}{\kern0pt}\isavar{sS}\ \isavar{x}{\isacharparenright}{\kern0pt}{\isacharsemicolon}{\kern0pt}\ \isavar{ent}\ \isavar{{\isasymDelta}}\ {\isacharparenleft}{\kern0pt}\isavar{sMem}\ \isavar{x}\ \isavar{F}{\isacharparenright}{\kern0pt}{\isacharsemicolon}{\kern0pt}\ \isavar{ent}\ \isavar{{\isasymDelta}}\ {\isacharparenleft}{\kern0pt}\isaconst{gzms}\ {\isacharbrackleft}{\kern0pt}\isavar{F}{\isacharbrackright}{\kern0pt}\ {\isasymdownharpoonleft}\ \isaconst{gset{\isacharunderscore}{\kern0pt}ops{\isachardot}{\kern0pt}gzacH{\isadigit{1}}}\ \isavar{sMem}\ \isavar{sAll}{\isacharparenright}{\kern0pt}{\isasymrbrakk}\ {\isasymLongrightarrow}\ \isavar{ent}\ \isavar{{\isasymDelta}}\ {\isacharparenleft}{\kern0pt}\isavar{sS}\ {\isacharparenleft}{\kern0pt}\isaconst{gsetW{\isacharunderscore}{\kern0pt}choice{\isachardot}{\kern0pt}gzch}\ \isavar{sMem}\ \isavar{sCh}\ \isavar{x}{\isacharparenright}{\kern0pt}{\isacharparenright}{\kern0pt}\isasep\isanewline%
}%
\SNIP{Hybrids-Paper-Statements:thm:gza-tv+1-2}{%
{\isasymlbrakk}\isaconst{gzaW{\isacharunderscore}{\kern0pt}ac}\ \isavar{sS}\ \isavar{sEq}\ \isavar{sMem}\ \isavar{sAll}\ \isavar{W}\ \isavar{HS}\ \isavar{ent}\ \isavar{sEmp}\ \isavar{sRep}\ \isavar{sCh}{\isacharsemicolon}{\kern0pt}\ \isaconst{wfcW}\ \isavar{W}\ \isavar{{\isasymDelta}}{\isacharsemicolon}{\kern0pt}\ \isavar{ent}\ \isavar{{\isasymDelta}}\ {\isacharparenleft}{\kern0pt}\isavar{sS}\ \isavar{F}{\isacharparenright}{\kern0pt}{\isacharsemicolon}{\kern0pt}\ \isavar{ent}\ \isavar{{\isasymDelta}}\ {\isacharparenleft}{\kern0pt}\isavar{sS}\ \isavar{x}{\isacharparenright}{\kern0pt}{\isacharsemicolon}{\kern0pt}\ \isavar{ent}\ \isavar{{\isasymDelta}}\ {\isacharparenleft}{\kern0pt}\isavar{sMem}\ \isavar{x}\ \isavar{F}{\isacharparenright}{\kern0pt}{\isacharsemicolon}{\kern0pt}\ \isavar{ent}\ \isavar{{\isasymDelta}}\ {\isacharparenleft}{\kern0pt}\isaconst{gzms}\ {\isacharbrackleft}{\kern0pt}\isavar{F}{\isacharbrackright}{\kern0pt}\ {\isasymdownharpoonleft}\ \isaconst{gset{\isacharunderscore}{\kern0pt}ops{\isachardot}{\kern0pt}gzacH{\isadigit{1}}}\ \isavar{sMem}\ \isavar{sAll}{\isacharparenright}{\kern0pt}{\isasymrbrakk}\ {\isasymLongrightarrow}\ \isavar{ent}\ \isavar{{\isasymDelta}}\ {\isacharparenleft}{\kern0pt}\isavar{sMem}\ {\isacharparenleft}{\kern0pt}\isaconst{gsetW{\isacharunderscore}{\kern0pt}choice{\isachardot}{\kern0pt}gzch}\ \isavar{sMem}\ \isavar{sCh}\ \isavar{x}{\isacharparenright}{\kern0pt}\ \isavar{x}{\isacharparenright}{\kern0pt}\isasep\isanewline%
}%
\SNIP{Hybrids-Paper-Statements:thm:gza-tv+1-3}{%
{\isasymlbrakk}\isaconst{gzaW{\isacharunderscore}{\kern0pt}ac}\ \isavar{sS}\ \isavar{sEq}\ \isavar{sMem}\ \isavar{sAll}\ \isavar{W}\ \isavar{HS}\ \isavar{ent}\ \isavar{sEmp}\ \isavar{sRep}\ \isavar{sCh}{\isacharsemicolon}{\kern0pt}\ \isaconst{wfcW}\ \isavar{W}\ \isavar{{\isasymDelta}}{\isacharsemicolon}{\kern0pt}\ \isavar{ent}\ \isavar{{\isasymDelta}}\ {\isacharparenleft}{\kern0pt}\isavar{sS}\ \isavar{F}{\isacharparenright}{\kern0pt}{\isacharsemicolon}{\kern0pt}\ \isavar{ent}\ \isavar{{\isasymDelta}}\ {\isacharparenleft}{\kern0pt}\isavar{sS}\ \isavar{x}{\isacharparenright}{\kern0pt}{\isacharsemicolon}{\kern0pt}\ \isavar{ent}\ \isavar{{\isasymDelta}}\ {\isacharparenleft}{\kern0pt}\isavar{sMem}\ \isavar{x}\ \isavar{F}{\isacharparenright}{\kern0pt}{\isacharsemicolon}{\kern0pt}\ \isavar{ent}\ \isavar{{\isasymDelta}}\ {\isacharparenleft}{\kern0pt}\isaconst{gzms}\ {\isacharbrackleft}{\kern0pt}\isavar{F}{\isacharbrackright}{\kern0pt}\ {\isasymdownharpoonleft}\ \isaconst{gset{\isacharunderscore}{\kern0pt}ops{\isachardot}{\kern0pt}gzacH{\isadigit{1}}}\ \isavar{sMem}\ \isavar{sAll}{\isacharparenright}{\kern0pt}{\isasymrbrakk}\ {\isasymLongrightarrow}\ \isavar{ent}\ \isavar{{\isasymDelta}}\ {\isacharparenleft}{\kern0pt}\isavar{sEq}\ {\isacharparenleft}{\kern0pt}\isaconst{gsetW{\isacharunderscore}{\kern0pt}choice{\isachardot}{\kern0pt}gzacF}\ \isavar{sMem}\ \isavar{sCh}\ \isactrlbold {\isasymcdot}\ \isavar{x}{\isacharparenright}{\kern0pt}\ {\isacharparenleft}{\kern0pt}\isaconst{gsetW{\isacharunderscore}{\kern0pt}choice{\isachardot}{\kern0pt}gzch}\ \isavar{sMem}\ \isavar{sCh}\ \isavar{x}{\isacharparenright}{\kern0pt}{\isacharparenright}{\kern0pt}}%
}%
\SNIP{Hybrids-Paper-Statements:thm:gza-uniq+1-0}{%
\isakeywordONE{thm}\isamarkupfalse%
\ gza{\isacharunderscore}{\kern0pt}uniq%
\isanewline%
}%
\SNIP{Hybrids-Paper-Statements:thm:gza-uniq+1-1}{%
\isa{{\isasymlbrakk}\isaconst{gzaW{\isacharunderscore}{\kern0pt}ac}\ \isavar{sS}\ \isavar{sEq}\ \isavar{sMem}\ \isavar{sAll}\ \isavar{W}\ \isavar{HS}\ \isavar{ent}\ \isavar{sEmp}\ \isavar{sRep}\ \isavar{sCh}{\isacharsemicolon}{\kern0pt}\ \isaconst{wfcW}\ \isavar{W}\ \isavar{{\isasymDelta}}{\isacharsemicolon}{\kern0pt}\ \isavar{ent}\ \isavar{{\isasymDelta}}\ {\isacharparenleft}{\kern0pt}\isavar{sS}\ \isavar{F}{\isacharparenright}{\kern0pt}{\isacharsemicolon}{\kern0pt}\ \isavar{ent}\ \isavar{{\isasymDelta}}\ {\isacharparenleft}{\kern0pt}\isavar{sS}\ \isavar{x}{\isacharparenright}{\kern0pt}{\isacharsemicolon}{\kern0pt}\ \isavar{ent}\ \isavar{{\isasymDelta}}\ {\isacharparenleft}{\kern0pt}\isavar{sMem}\ \isavar{x}\ \isavar{F}{\isacharparenright}{\kern0pt}{\isacharsemicolon}{\kern0pt}\ \isavar{ent}\ \isavar{{\isasymDelta}}\ {\isacharparenleft}{\kern0pt}\isaconst{gzms}\ {\isacharbrackleft}{\kern0pt}\isavar{F}{\isacharbrackright}{\kern0pt}\ {\isasymdownharpoonleft}\ \isaconst{gset{\isacharunderscore}{\kern0pt}ops{\isachardot}{\kern0pt}gzacH{\isadigit{1}}}\ \isavar{sMem}\ \isavar{sAll}{\isacharparenright}{\kern0pt}{\isacharsemicolon}{\kern0pt}\ \isavar{ent}\ \isavar{{\isasymDelta}}\ {\isacharparenleft}{\kern0pt}\isaconst{gzms}\ {\isacharbrackleft}{\kern0pt}\isavar{F}{\isacharbrackright}{\kern0pt}\ {\isasymdownharpoonleft}\ \isaconst{gset{\isacharunderscore}{\kern0pt}ops{\isachardot}{\kern0pt}gzacH{\isadigit{2}}}\ \isavar{sEq}\ \isavar{sMem}\ \isavar{sAll}{\isacharparenright}{\kern0pt}{\isacharsemicolon}{\kern0pt}\ \isavar{ent}\ \isavar{{\isasymDelta}}\ {\isacharparenleft}{\kern0pt}\isavar{sS}\ \isavar{w{\isacharprime}{\kern0pt}}{\isacharparenright}{\kern0pt}{\isacharsemicolon}{\kern0pt}\ \isavar{ent}\ \isavar{{\isasymDelta}}\ {\isacharparenleft}{\kern0pt}\isavar{sMem}\ \isavar{w{\isacharprime}{\kern0pt}}\ \isavar{x}{\isacharparenright}{\kern0pt}{\isacharsemicolon}{\kern0pt}\ \isavar{ent}\ \isavar{{\isasymDelta}}\ {\isacharparenleft}{\kern0pt}\isavar{sMem}\ \isavar{w{\isacharprime}{\kern0pt}}\ {\isacharparenleft}{\kern0pt}\isavar{sRep}\ \isavar{F}\ {\isacharparenleft}{\kern0pt}\isaconst{gsetW{\isacharunderscore}{\kern0pt}choice{\isachardot}{\kern0pt}gzacF}\ \isavar{sMem}\ \isavar{sCh}{\isacharparenright}{\kern0pt}{\isacharparenright}{\kern0pt}{\isacharparenright}{\kern0pt}{\isasymrbrakk}\ {\isasymLongrightarrow}\ \isavar{ent}\ \isavar{{\isasymDelta}}\ {\isacharparenleft}{\kern0pt}\isavar{sEq}\ \isavar{w{\isacharprime}{\kern0pt}}\ {\isacharparenleft}{\kern0pt}\isaconst{gsetW{\isacharunderscore}{\kern0pt}choice{\isachardot}{\kern0pt}gzch}\ \isavar{sMem}\ \isavar{sCh}\ \isavar{x}{\isacharparenright}{\kern0pt}{\isacharparenright}{\kern0pt}}%
}%
\SNIP{Hybrids-Paper-Statements:context:gzcm-model1+3-0}{%
\isakeywordONE{context}\isamarkupfalse%
\ gzcm{\isacharunderscore}{\kern0pt}model{\isadigit{1}}%
}%
\SNIP{Hybrids-Paper-Statements:thm:gzcm-sound1+1-0}{%
\isakeywordONE{thm}\isamarkupfalse%
\ gzcm{\isacharunderscore}{\kern0pt}sound{\isadigit{1}}%
\isanewline%
}%
\SNIP{Hybrids-Paper-Statements:thm:gzcm-sound1+1-1}{%
\isa{\isaconst{gzcm{\isacharunderscore}{\kern0pt}model{\isadigit{1}}}\ \isavar{mem}\ \isavar{memp}\ \isavar{mpair}\ \isavar{muni}\ \isavar{mpow}\ \isavar{mrep}\ \isavar{msep}\ \isavar{momg}\ \isavar{mch}\ \isavar{gzh}\ \isavar{gzv}\ \isavar{ClsS}\ \isavar{ClsR}\ \isavar{ClsE}\ {\isasymLongrightarrow}\ {\isasymnot}\ \isaconst{gzf{\isacharunderscore}{\kern0pt}ent}\ \isavar{gp}\ {\isacharbraceleft}{\kern0pt}{\isacharbar}{\kern0pt}{\isacharbar}{\kern0pt}{\isacharbraceright}{\kern0pt}\ {\isacharparenleft}{\kern0pt}\isactrlbold {\isadigit{0}}\ \isactrlbold {\isacharequal}{\kern0pt}\ \isactrlbold {\isadigit{1}}{\isacharparenright}{\kern0pt}}%
}%
\SNIP{Hybrids-Paper-Statements:context:gzcm-model1-core+1-0}{%
\isakeywordONE{context}\isamarkupfalse%
\ gzcm{\isacharunderscore}{\kern0pt}model{\isadigit{1}}{\isacharunderscore}{\kern0pt}core%
}%
\SNIP{Hybrids-Paper-Statements:thm:gzcm-tier2-core+1-0}{%
\isakeywordONE{thm}\isamarkupfalse%
\ gzcm{\isacharunderscore}{\kern0pt}tier{\isadigit{2}}{\isacharunderscore}{\kern0pt}core%
\isanewline%
}%
\SNIP{Hybrids-Paper-Statements:thm:gzcm-tier2-core+1-1}{%
\isa{\isaconst{gzcm{\isacharunderscore}{\kern0pt}model{\isadigit{1}}{\isacharunderscore}{\kern0pt}core}\ \isavar{mem}\ \isavar{memp}\ \isavar{mpair}\ \isavar{muni}\ \isavar{mpow}\ \isavar{mrep}\ \isavar{msep}\ \isavar{momg}\ \isavar{mch}\ \isavar{gzh}\ \isavar{gzv}\ \isavar{ClsS}\ \isavar{ClsR}\ \isavar{ClsE}\ {\isasymLongrightarrow}\ \isaconst{gzcm{\isacharunderscore}{\kern0pt}model{\isadigit{2}}{\isacharunderscore}{\kern0pt}core}\ \isavar{mem}\ \isavar{memp}\ \isavar{mpair}\ \isavar{muni}\ \isavar{mpow}\ \isavar{mrep}\ \isavar{msep}\ \isavar{momg}\ \isavar{mch}\ \isavar{gzh}\ \isavar{gzv}\ \isavar{ClsS}\ \isavar{ClsR}}%
}%
\SNIP{Hybrids-Paper-Statements:context:gzf-evalO+1-0}{%
\isakeywordONE{context}\isamarkupfalse%
\ gzf{\isacharunderscore}{\kern0pt}evalO%
}%
\SNIP{Hybrids-Paper-Statements:thm:gzf-arith-true-w+3-0}{%
\isakeywordONE{thm}\isamarkupfalse%
\ gzf{\isacharunderscore}{\kern0pt}arith{\isacharunderscore}{\kern0pt}true{\isacharunderscore}{\kern0pt}w%
\isanewline%
}%
\SNIP{Hybrids-Paper-Statements:thm:gzf-arith-true-w+3-1}{%
\isa{{\isasymlbrakk}\isaconst{gzf{\isacharunderscore}{\kern0pt}evalO}\ \isavar{mem}\ \isavar{memp}\ \isavar{mpair}\ \isavar{muni}\ \isavar{mpow}\ \isavar{mrep}\ \isavar{msep}\ \isavar{momg}\ \isavar{mch}\ \isavar{gzh}\ \isavar{gzv}{\isacharsemicolon}{\kern0pt}\ \isaconst{gz{\isacharunderscore}{\kern0pt}fpmodel}\ \isavar{mem}\ \isavar{memp}\ \isavar{mpair}\ \isavar{muni}\ \isavar{mpow}\ \isavar{mrep}\ \isavar{msep}\ \isavar{momg}\ \isavar{mch}\ \isavar{gzh}\ \isavar{gzv}{\isacharsemicolon}{\kern0pt}\ \isaconst{gzf{\isacharunderscore}{\kern0pt}ent}\ \isavar{gp}\ {\isacharbraceleft}{\kern0pt}{\isacharbar}{\kern0pt}{\isacharbar}{\kern0pt}{\isacharbraceright}{\kern0pt}\ \isavar{c}{\isacharsemicolon}{\kern0pt}\ \isaconst{wft}\ \isavar{c}{\isacharsemicolon}{\kern0pt}\ \isaconst{Syntax{\isacharunderscore}{\kern0pt}Term{\isachardot}{\kern0pt}closed}\ \isavar{c}{\isasymrbrakk}\ {\isasymLongrightarrow}\ \isaconst{omv}\ \isavar{c}\ {\isasymlbrace}\isaconst{True}{\isasymrbrace}}%
}%
\SNIP{Hybrids-Paper-Statements:context:rim-host+1-0}{%
\isakeywordONE{context}\isamarkupfalse%
\ rim{\isacharunderscore}{\kern0pt}host%
}%
\SNIP{Hybrids-Paper-Statements:thm:imp-E+1-0}{%
\isakeywordONE{thm}\isamarkupfalse%
\ imp{\isacharunderscore}{\kern0pt}E%
\isanewline%
}%
\SNIP{Hybrids-Paper-Statements:thm:imp-E+1-1}{%
\isa{{\isasymlbrakk}\isaconst{rim{\isacharunderscore}{\kern0pt}host}\ \isavar{W}\ \isavar{HS}\ \isavar{ent}\ \isavar{adm}\ \isavar{imp}{\isacharsemicolon}{\kern0pt}\ \isavar{ent}\ \isavar{{\isasymGamma}}\ {\isacharparenleft}{\kern0pt}\isavar{imp}\ \isavar{D}\ \isavar{x}\ \isavar{x{\isacharprime}{\kern0pt}}\ \isavar{w}\ \isavar{es}\ \isavar{b}{\isacharparenright}{\kern0pt}{\isacharsemicolon}{\kern0pt}\ \isavar{ent}\ \isavar{{\isasymGamma}}\ {\isacharparenleft}{\kern0pt}\isaconst{rim{\isacharunderscore}{\kern0pt}hyp}\ \isavar{imp}\ \isavar{D}\ \isaconst{gmsV}\ \isavar{es}\ \isavar{x}\ \isavar{x{\isacharprime}{\kern0pt}}\ \isavar{w}{\isacharparenright}{\kern0pt}{\isacharsemicolon}{\kern0pt}\ \isavar{W}\ \isavar{b}{\isasymrbrakk}\ {\isasymLongrightarrow}\ \isavar{ent}\ \isavar{{\isasymGamma}}\ \isavar{b}}%
}%
\SNIP{Hybrids-Paper-Statements:thm:imp-I+1-0}{%
\isakeywordONE{thm}\isamarkupfalse%
\ imp{\isacharunderscore}{\kern0pt}I%
\isanewline%
}%
\SNIP{Hybrids-Paper-Statements:thm:imp-I+1-1}{%
\isa{{\isasymlbrakk}\isaconst{rim{\isacharunderscore}{\kern0pt}host}\ \isavar{W}\ \isavar{HS}\ \isavar{ent}\ \isavar{adm}\ \isavar{imp}{\isacharsemicolon}{\kern0pt}\ \isavar{adm}\ \isavar{D}{\isacharsemicolon}{\kern0pt}\ \isavar{ent}\ \isavar{{\isasymGamma}}\ {\isacharparenleft}{\kern0pt}\isavar{x}\ \isactrlbold N{\isacharparenright}{\kern0pt}{\isacharsemicolon}{\kern0pt}\ \isavar{ent}\ \isavar{{\isasymGamma}}\ {\isacharparenleft}{\kern0pt}\isavar{x{\isacharprime}{\kern0pt}}\ \isactrlbold N{\isacharparenright}{\kern0pt}{\isacharsemicolon}{\kern0pt}\ \isavar{ent}\ \isavar{{\isasymGamma}}\ {\isacharparenleft}{\kern0pt}\isavar{w}\ \isactrlbold N{\isacharparenright}{\kern0pt}{\isacharsemicolon}{\kern0pt}\ {\isasymforall}\isabound{e}{\isasymin}\isaconst{set}\ \isavar{es}{\isachardot}{\kern0pt}\ \isavar{ent}\ \isavar{{\isasymGamma}}\ {\isacharparenleft}{\kern0pt}\isabound{e}\ \isactrlbold N{\isacharparenright}{\kern0pt}{\isacharsemicolon}{\kern0pt}\ \isavar{ent}\ {\isacharparenleft}{\kern0pt}\isaconst{rim{\isacharunderscore}{\kern0pt}hyp}\ \isavar{imp}\ \isavar{D}\ \isaconst{gmsV}\ \isavar{es}\ \isavar{x}\ \isavar{x{\isacharprime}{\kern0pt}}\ \isavar{w}\ {\isasymtriangleright}\ \isavar{{\isasymGamma}}{\isacharparenright}{\kern0pt}\ \isavar{b}{\isasymrbrakk}\ {\isasymLongrightarrow}\ \isavar{ent}\ \isavar{{\isasymGamma}}\ {\isacharparenleft}{\kern0pt}\isavar{imp}\ \isavar{D}\ \isavar{x}\ \isavar{x{\isacharprime}{\kern0pt}}\ \isavar{w}\ \isavar{es}\ \isavar{b}{\isacharparenright}{\kern0pt}}%
}%
\SNIP{Hybrids-Paper-Statements:thm:rim-C-subRec+1-0}{%
\isakeywordONE{thm}\isamarkupfalse%
\ rim{\isacharunderscore}{\kern0pt}C{\isacharunderscore}{\kern0pt}subRec%
\isanewline%
}%
\SNIP{Hybrids-Paper-Statements:thm:rim-C-subRec+1-1}{%
\isa{\isaconst{rim{\isacharunderscore}{\kern0pt}host}\ \isavar{W}\ \isavar{HS}\ \isavar{ent}\ \isavar{adm}\ \isavar{imp}\ {\isasymLongrightarrow}\ \isaconst{rga{\isachardot}{\kern0pt}gmkC}\ {\isacharparenleft}{\kern0pt}\isaconst{gms{\isacharunderscore}{\kern0pt}subO}\ \isavar{{\isasymtau}}\ {\isacharparenleft}{\kern0pt}\isaconst{gmsRec}\ \isavar{w}\ \isavar{y}\ \isavar{z}{\isacharparenright}{\kern0pt}{\isacharparenright}{\kern0pt}\ \isavar{{\isasymrho}}\ {\isacharequal}{\kern0pt}\ \isaconst{rga{\isachardot}{\kern0pt}gmkRc}\ {\isacharparenleft}{\kern0pt}\isaconst{rga{\isachardot}{\kern0pt}gmkC}\ {\isacharparenleft}{\kern0pt}\isaconst{gms{\isacharunderscore}{\kern0pt}subO}\ \isavar{{\isasymtau}}\ \isavar{w}{\isacharparenright}{\kern0pt}\ \isavar{{\isasymrho}}{\isacharparenright}{\kern0pt}\ {\isacharparenleft}{\kern0pt}\isaconst{rga{\isachardot}{\kern0pt}gmkC}\ {\isacharparenleft}{\kern0pt}\isaconst{gms{\isacharunderscore}{\kern0pt}subO}\ \isavar{{\isasymtau}}\ \isavar{y}{\isacharparenright}{\kern0pt}\ \isavar{{\isasymrho}}{\isacharparenright}{\kern0pt}\ {\isacharparenleft}{\kern0pt}\isaconst{rga{\isachardot}{\kern0pt}gmkC}\ {\isacharparenleft}{\kern0pt}\isaconst{gms{\isacharunderscore}{\kern0pt}subO}\ \isavar{{\isasymtau}}\ {\isacharparenleft}{\kern0pt}\isaconst{gmsLam}\ {\isacharparenleft}{\kern0pt}\isaconst{gmsLam}\ \isavar{z}{\isacharparenright}{\kern0pt}{\isacharparenright}{\kern0pt}{\isacharparenright}{\kern0pt}\ \isavar{{\isasymrho}}{\isacharparenright}{\kern0pt}}%
}%
\SNIP{Hybrids-Paper-Statements:thm:rim-EG-sub+1-0}{%
\isakeywordONE{thm}\isamarkupfalse%
\ rim{\isacharunderscore}{\kern0pt}EG{\isacharunderscore}{\kern0pt}sub%
\isanewline%
}%
\SNIP{Hybrids-Paper-Statements:thm:rim-EG-sub+1-1}{%
\isa{{\isasymlbrakk}\isaconst{rim{\isacharunderscore}{\kern0pt}host}\ \isavar{W}\ \isavar{HS}\ \isavar{ent}\ \isavar{adm}\ \isavar{imp}{\isacharsemicolon}{\kern0pt}\ \isaconst{rim{\isacharunderscore}{\kern0pt}host{\isachardot}{\kern0pt}rim{\isacharunderscore}{\kern0pt}EG}\ \isavar{ent}\ \isavar{imp}\ \isavar{{\isasymDelta}{\isacharprime}{\kern0pt}}\ \isavar{a}\ \isavar{A}{\isacharsemicolon}{\kern0pt}\ \isaconst{rim{\isacharunderscore}{\kern0pt}host{\isachardot}{\kern0pt}rim{\isacharunderscore}{\kern0pt}SubR}\ \isavar{ent}\ \isavar{imp}\ \isavar{{\isasymsigma}}\ \isavar{{\isasymDelta}}\ \isavar{{\isasymDelta}{\isacharprime}{\kern0pt}}{\isasymrbrakk}\ {\isasymLongrightarrow}\ \isaconst{rim{\isacharunderscore}{\kern0pt}host{\isachardot}{\kern0pt}rim{\isacharunderscore}{\kern0pt}EG}\ \isavar{ent}\ \isavar{imp}\ \isavar{{\isasymDelta}}\ {\isacharparenleft}{\kern0pt}\isaconst{gms{\isacharunderscore}{\kern0pt}subO}\ \isavar{{\isasymsigma}}\ \isavar{a}{\isacharparenright}{\kern0pt}\ {\isacharparenleft}{\kern0pt}\isaconst{gms{\isacharunderscore}{\kern0pt}subT}\ \isavar{{\isasymsigma}}\ \isavar{A}{\isacharparenright}{\kern0pt}}%
}%
\SNIP{Hybrids-Paper-Statements:thm:rim-KT-RelEq+1-0}{%
\isakeywordONE{thm}\isamarkupfalse%
\ rim{\isacharunderscore}{\kern0pt}KT{\isacharunderscore}{\kern0pt}RelEq%
\isanewline%
}%
\SNIP{Hybrids-Paper-Statements:thm:rim-KT-RelEq+1-1}{%
\isa{{\isasymlbrakk}\isaconst{rim{\isacharunderscore}{\kern0pt}host}\ \isavar{W}\ \isavar{HS}\ \isavar{ent}\ \isavar{adm}\ \isavar{imp}{\isacharsemicolon}{\kern0pt}\ \isaconst{rim{\isacharunderscore}{\kern0pt}host{\isachardot}{\kern0pt}rim{\isacharunderscore}{\kern0pt}RelEq}\ \isavar{ent}\ \isavar{imp}\ \isavar{{\isasymDelta}{\isadigit{1}}{\isachardot}{\kern0pt}{\isadigit{0}}}\ \isavar{{\isasymDelta}{\isadigit{2}}{\isachardot}{\kern0pt}{\isadigit{0}}}{\isacharsemicolon}{\kern0pt}\ \isaconst{rim{\isacharunderscore}{\kern0pt}host{\isachardot}{\kern0pt}rim{\isacharunderscore}{\kern0pt}KT}\ \isavar{ent}\ \isavar{adm}\ \isavar{imp}\ \isavar{{\isasymDelta}{\isadigit{1}}{\isachardot}{\kern0pt}{\isadigit{0}}}\ \isavar{Zt}{\isasymrbrakk}\ {\isasymLongrightarrow}\ \isaconst{rim{\isacharunderscore}{\kern0pt}host{\isachardot}{\kern0pt}rim{\isacharunderscore}{\kern0pt}KT}\ \isavar{ent}\ \isavar{adm}\ \isavar{imp}\ \isavar{{\isasymDelta}{\isadigit{2}}{\isachardot}{\kern0pt}{\isadigit{0}}}\ \isavar{Zt}}%
}%
\SNIP{Hybrids-Paper-Statements:thm:rim-KT-sub+1-0}{%
\isakeywordONE{thm}\isamarkupfalse%
\ rim{\isacharunderscore}{\kern0pt}KT{\isacharunderscore}{\kern0pt}sub%
\isanewline%
}%
\SNIP{Hybrids-Paper-Statements:thm:rim-KT-sub+1-1}{%
\isa{{\isasymlbrakk}\isaconst{rim{\isacharunderscore}{\kern0pt}host}\ \isavar{W}\ \isavar{HS}\ \isavar{ent}\ \isavar{adm}\ \isavar{imp}{\isacharsemicolon}{\kern0pt}\ \isaconst{rim{\isacharunderscore}{\kern0pt}host{\isachardot}{\kern0pt}rim{\isacharunderscore}{\kern0pt}KT}\ \isavar{ent}\ \isavar{adm}\ \isavar{imp}\ \isavar{{\isasymDelta}{\isacharprime}{\kern0pt}}\ \isavar{Y}{\isacharsemicolon}{\kern0pt}\ \isaconst{rim{\isacharunderscore}{\kern0pt}host{\isachardot}{\kern0pt}rim{\isacharunderscore}{\kern0pt}SubR}\ \isavar{ent}\ \isavar{imp}\ \isavar{{\isasymsigma}}\ \isavar{{\isasymDelta}}\ \isavar{{\isasymDelta}{\isacharprime}{\kern0pt}}{\isasymrbrakk}\ {\isasymLongrightarrow}\ \isaconst{rim{\isacharunderscore}{\kern0pt}host{\isachardot}{\kern0pt}rim{\isacharunderscore}{\kern0pt}KT}\ \isavar{ent}\ \isavar{adm}\ \isavar{imp}\ \isavar{{\isasymDelta}}\ {\isacharparenleft}{\kern0pt}\isaconst{gms{\isacharunderscore}{\kern0pt}subT}\ \isavar{{\isasymsigma}}\ \isavar{Y}{\isacharparenright}{\kern0pt}}%
}%
\SNIP{Hybrids-Paper-Statements:thm:rim-KTb-Fin+1-0}{%
\isakeywordONE{thm}\isamarkupfalse%
\ rim{\isacharunderscore}{\kern0pt}KTb{\isacharunderscore}{\kern0pt}Fin%
\isanewline%
}%
\SNIP{Hybrids-Paper-Statements:thm:rim-KTb-Fin+1-1}{%
\isa{\isaconst{rim{\isacharunderscore}{\kern0pt}host}\ \isavar{W}\ \isavar{HS}\ \isavar{ent}\ \isavar{adm}\ \isavar{imp}\ {\isasymLongrightarrow}\ \isaconst{rim{\isacharunderscore}{\kern0pt}host{\isachardot}{\kern0pt}rim{\isacharunderscore}{\kern0pt}KTb}\ \isavar{ent}\ \isavar{imp}\ \isavar{{\isasymDelta}}\ {\isacharparenleft}{\kern0pt}\isaconst{gmsFin}\ \isavar{n}{\isacharparenright}{\kern0pt}}%
}%
\SNIP{Hybrids-Paper-Statements:thm:rim-KTb-Id+1-0}{%
\isakeywordONE{thm}\isamarkupfalse%
\ rim{\isacharunderscore}{\kern0pt}KTb{\isacharunderscore}{\kern0pt}Id%
\isanewline%
}%
\SNIP{Hybrids-Paper-Statements:thm:rim-KTb-Id+1-1}{%
\isa{{\isasymlbrakk}\isaconst{rim{\isacharunderscore}{\kern0pt}host}\ \isavar{W}\ \isavar{HS}\ \isavar{ent}\ \isavar{adm}\ \isavar{imp}{\isacharsemicolon}{\kern0pt}\ \isaconst{rim{\isacharunderscore}{\kern0pt}host{\isachardot}{\kern0pt}rim{\isacharunderscore}{\kern0pt}KC}\ \isavar{ent}\ \isavar{adm}\ \isavar{imp}\ \isavar{{\isasymDelta}}{\isacharsemicolon}{\kern0pt}\ \isaconst{rim{\isacharunderscore}{\kern0pt}host{\isachardot}{\kern0pt}rim{\isacharunderscore}{\kern0pt}KTb}\ \isavar{ent}\ \isavar{imp}\ \isavar{{\isasymDelta}}\ \isavar{A}{\isacharsemicolon}{\kern0pt}\ \isaconst{rim{\isacharunderscore}{\kern0pt}host{\isachardot}{\kern0pt}rim{\isacharunderscore}{\kern0pt}EG}\ \isavar{ent}\ \isavar{imp}\ \isavar{{\isasymDelta}}\ \isavar{a}\ \isavar{A}{\isacharsemicolon}{\kern0pt}\ \isaconst{rim{\isacharunderscore}{\kern0pt}host{\isachardot}{\kern0pt}rim{\isacharunderscore}{\kern0pt}EG}\ \isavar{ent}\ \isavar{imp}\ \isavar{{\isasymDelta}}\ \isavar{b}\ \isavar{A}{\isasymrbrakk}\ {\isasymLongrightarrow}\ \isaconst{rim{\isacharunderscore}{\kern0pt}host{\isachardot}{\kern0pt}rim{\isacharunderscore}{\kern0pt}KTb}\ \isavar{ent}\ \isavar{imp}\ \isavar{{\isasymDelta}}\ {\isacharparenleft}{\kern0pt}\isaconst{gmsId}\ \isavar{A}\ \isavar{a}\ \isavar{b}{\isacharparenright}{\kern0pt}}%
}%
\SNIP{Hybrids-Paper-Statements:thm:rim-KTb-Nat+1-0}{%
\isakeywordONE{thm}\isamarkupfalse%
\ rim{\isacharunderscore}{\kern0pt}KTb{\isacharunderscore}{\kern0pt}Nat%
\isanewline%
}%
\SNIP{Hybrids-Paper-Statements:thm:rim-KTb-Nat+1-1}{%
\isa{\isaconst{rim{\isacharunderscore}{\kern0pt}host}\ \isavar{W}\ \isavar{HS}\ \isavar{ent}\ \isavar{adm}\ \isavar{imp}\ {\isasymLongrightarrow}\ \isaconst{rim{\isacharunderscore}{\kern0pt}host{\isachardot}{\kern0pt}rim{\isacharunderscore}{\kern0pt}KTb}\ \isavar{ent}\ \isavar{imp}\ \isavar{{\isasymDelta}}\ \isaconst{gmsNat}}%
}%
\SNIP{Hybrids-Paper-Statements:thm:rim-KTb-Pi+1-0}{%
\isakeywordONE{thm}\isamarkupfalse%
\ rim{\isacharunderscore}{\kern0pt}KTb{\isacharunderscore}{\kern0pt}Pi%
\isanewline%
}%
\SNIP{Hybrids-Paper-Statements:thm:rim-KTb-Pi+1-1}{%
\isa{{\isasymlbrakk}\isaconst{rim{\isacharunderscore}{\kern0pt}host}\ \isavar{W}\ \isavar{HS}\ \isavar{ent}\ \isavar{adm}\ \isavar{imp}{\isacharsemicolon}{\kern0pt}\ \isaconst{rim{\isacharunderscore}{\kern0pt}host{\isachardot}{\kern0pt}rim{\isacharunderscore}{\kern0pt}KC}\ \isavar{ent}\ \isavar{adm}\ \isavar{imp}\ \isavar{{\isasymDelta}}{\isacharsemicolon}{\kern0pt}\ \isaconst{rim{\isacharunderscore}{\kern0pt}host{\isachardot}{\kern0pt}rim{\isacharunderscore}{\kern0pt}KTb}\ \isavar{ent}\ \isavar{imp}\ \isavar{{\isasymDelta}}\ \isavar{X}{\isacharsemicolon}{\kern0pt}\ \isaconst{rim{\isacharunderscore}{\kern0pt}host{\isachardot}{\kern0pt}rim{\isacharunderscore}{\kern0pt}KTb}\ \isavar{ent}\ \isavar{imp}\ {\isacharparenleft}{\kern0pt}\isavar{X}\ {\isacharhash}{\kern0pt}\ \isavar{{\isasymDelta}}{\isacharparenright}{\kern0pt}\ \isavar{Y}{\isacharsemicolon}{\kern0pt}\ \isavar{adm}\ \isavar{X}{\isasymrbrakk}\ {\isasymLongrightarrow}\ \isaconst{rim{\isacharunderscore}{\kern0pt}host{\isachardot}{\kern0pt}rim{\isacharunderscore}{\kern0pt}KTb}\ \isavar{ent}\ \isavar{imp}\ \isavar{{\isasymDelta}}\ {\isacharparenleft}{\kern0pt}\isaconst{gmsPi}\ \isavar{X}\ \isavar{Y}{\isacharparenright}{\kern0pt}}%
}%
\SNIP{Hybrids-Paper-Statements:thm:rim-KTb-Plus+1-0}{%
\isakeywordONE{thm}\isamarkupfalse%
\ rim{\isacharunderscore}{\kern0pt}KTb{\isacharunderscore}{\kern0pt}Plus%
\isanewline%
}%
\SNIP{Hybrids-Paper-Statements:thm:rim-KTb-Plus+1-1}{%
\isa{{\isasymlbrakk}\isaconst{rim{\isacharunderscore}{\kern0pt}host}\ \isavar{W}\ \isavar{HS}\ \isavar{ent}\ \isavar{adm}\ \isavar{imp}{\isacharsemicolon}{\kern0pt}\ \isaconst{rim{\isacharunderscore}{\kern0pt}host{\isachardot}{\kern0pt}rim{\isacharunderscore}{\kern0pt}KC}\ \isavar{ent}\ \isavar{adm}\ \isavar{imp}\ \isavar{{\isasymDelta}}{\isacharsemicolon}{\kern0pt}\ \isaconst{rim{\isacharunderscore}{\kern0pt}host{\isachardot}{\kern0pt}rim{\isacharunderscore}{\kern0pt}KTb}\ \isavar{ent}\ \isavar{imp}\ \isavar{{\isasymDelta}}\ \isavar{A}{\isacharsemicolon}{\kern0pt}\ \isaconst{rim{\isacharunderscore}{\kern0pt}host{\isachardot}{\kern0pt}rim{\isacharunderscore}{\kern0pt}KTb}\ \isavar{ent}\ \isavar{imp}\ \isavar{{\isasymDelta}}\ \isavar{B}{\isasymrbrakk}\ {\isasymLongrightarrow}\ \isaconst{rim{\isacharunderscore}{\kern0pt}host{\isachardot}{\kern0pt}rim{\isacharunderscore}{\kern0pt}KTb}\ \isavar{ent}\ \isavar{imp}\ \isavar{{\isasymDelta}}\ {\isacharparenleft}{\kern0pt}\isaconst{gmsPlus}\ \isavar{A}\ \isavar{B}{\isacharparenright}{\kern0pt}}%
}%
\SNIP{Hybrids-Paper-Statements:thm:rim-KTb-Sig+1-0}{%
\isakeywordONE{thm}\isamarkupfalse%
\ rim{\isacharunderscore}{\kern0pt}KTb{\isacharunderscore}{\kern0pt}Sig%
\isanewline%
}%
\SNIP{Hybrids-Paper-Statements:thm:rim-KTb-Sig+1-1}{%
\isa{{\isasymlbrakk}\isaconst{rim{\isacharunderscore}{\kern0pt}host}\ \isavar{W}\ \isavar{HS}\ \isavar{ent}\ \isavar{adm}\ \isavar{imp}{\isacharsemicolon}{\kern0pt}\ \isaconst{rim{\isacharunderscore}{\kern0pt}host{\isachardot}{\kern0pt}rim{\isacharunderscore}{\kern0pt}KC}\ \isavar{ent}\ \isavar{adm}\ \isavar{imp}\ \isavar{{\isasymDelta}}{\isacharsemicolon}{\kern0pt}\ \isaconst{rim{\isacharunderscore}{\kern0pt}host{\isachardot}{\kern0pt}rim{\isacharunderscore}{\kern0pt}KTb}\ \isavar{ent}\ \isavar{imp}\ \isavar{{\isasymDelta}}\ \isavar{A}{\isacharsemicolon}{\kern0pt}\ \isaconst{rim{\isacharunderscore}{\kern0pt}host{\isachardot}{\kern0pt}rim{\isacharunderscore}{\kern0pt}KTb}\ \isavar{ent}\ \isavar{imp}\ {\isacharparenleft}{\kern0pt}\isavar{A}\ {\isacharhash}{\kern0pt}\ \isavar{{\isasymDelta}}{\isacharparenright}{\kern0pt}\ \isavar{B}{\isasymrbrakk}\ {\isasymLongrightarrow}\ \isaconst{rim{\isacharunderscore}{\kern0pt}host{\isachardot}{\kern0pt}rim{\isacharunderscore}{\kern0pt}KTb}\ \isavar{ent}\ \isavar{imp}\ \isavar{{\isasymDelta}}\ {\isacharparenleft}{\kern0pt}\isaconst{gmsSig}\ \isavar{A}\ \isavar{B}{\isacharparenright}{\kern0pt}}%
}%
\SNIP{Hybrids-Paper-Statements:thm:rim-KTb-refl+1-0}{%
\isakeywordONE{thm}\isamarkupfalse%
\ rim{\isacharunderscore}{\kern0pt}KTb{\isacharunderscore}{\kern0pt}refl%
\isanewline%
}%
\SNIP{Hybrids-Paper-Statements:thm:rim-KTb-refl+1-1}{%
\isa{{\isasymlbrakk}\isaconst{rim{\isacharunderscore}{\kern0pt}host}\ \isavar{W}\ \isavar{HS}\ \isavar{ent}\ \isavar{adm}\ \isavar{imp}{\isacharsemicolon}{\kern0pt}\ \isaconst{rim{\isacharunderscore}{\kern0pt}host{\isachardot}{\kern0pt}rim{\isacharunderscore}{\kern0pt}KTb}\ \isavar{ent}\ \isavar{imp}\ \isavar{{\isasymDelta}}\ \isavar{X}{\isacharsemicolon}{\kern0pt}\ \isaconst{rim{\isacharunderscore}{\kern0pt}host{\isachardot}{\kern0pt}rim{\isacharunderscore}{\kern0pt}Rel}\ \isavar{ent}\ \isavar{imp}\ \isavar{{\isasymTheta}}\ \isavar{{\isasymDelta}}\ \isavar{{\isasymtau}}\ \isavar{{\isasymrho}}\ \isavar{{\isasymtau}}\ \isavar{{\isasymrho}}{\isacharsemicolon}{\kern0pt}\ \isavar{ent}\ \isavar{{\isasymTheta}}\ {\isacharparenleft}{\kern0pt}\isavar{z}\ \isactrlbold N{\isacharparenright}{\kern0pt}{\isacharsemicolon}{\kern0pt}\ \isavar{ent}\ \isavar{{\isasymTheta}}\ {\isacharparenleft}{\kern0pt}\isavar{z{\isacharprime}{\kern0pt}}\ \isactrlbold N{\isacharparenright}{\kern0pt}{\isacharsemicolon}{\kern0pt}\ \isavar{ent}\ \isavar{{\isasymTheta}}\ {\isacharparenleft}{\kern0pt}\isaconst{rim{\isacharunderscore}{\kern0pt}per}\ \isavar{imp}\ \isavar{X}\ \isavar{{\isasymtau}}\ \isavar{{\isasymrho}}\ \isavar{z}\ \isavar{z{\isacharprime}{\kern0pt}}{\isacharparenright}{\kern0pt}{\isasymrbrakk}\ {\isasymLongrightarrow}\ \isavar{ent}\ \isavar{{\isasymTheta}}\ {\isacharparenleft}{\kern0pt}\isaconst{rim{\isacharunderscore}{\kern0pt}per}\ \isavar{imp}\ \isavar{X}\ \isavar{{\isasymtau}}\ \isavar{{\isasymrho}}\ \isavar{z}\ \isavar{z}{\isacharparenright}{\kern0pt}}%
}%
\SNIP{Hybrids-Paper-Statements:thm:rim-KTb-sub+1-0}{%
\isakeywordONE{thm}\isamarkupfalse%
\ rim{\isacharunderscore}{\kern0pt}KTb{\isacharunderscore}{\kern0pt}sub%
\isanewline%
}%
\SNIP{Hybrids-Paper-Statements:thm:rim-KTb-sub+1-1}{%
\isa{{\isasymlbrakk}\isaconst{rim{\isacharunderscore}{\kern0pt}host}\ \isavar{W}\ \isavar{HS}\ \isavar{ent}\ \isavar{adm}\ \isavar{imp}{\isacharsemicolon}{\kern0pt}\ \isaconst{rim{\isacharunderscore}{\kern0pt}host{\isachardot}{\kern0pt}rim{\isacharunderscore}{\kern0pt}KTb}\ \isavar{ent}\ \isavar{imp}\ \isavar{{\isasymDelta}{\isacharprime}{\kern0pt}}\ \isavar{Y}{\isacharsemicolon}{\kern0pt}\ \isaconst{rim{\isacharunderscore}{\kern0pt}host{\isachardot}{\kern0pt}rim{\isacharunderscore}{\kern0pt}SubR}\ \isavar{ent}\ \isavar{imp}\ \isavar{{\isasymsigma}}\ \isavar{{\isasymDelta}}\ \isavar{{\isasymDelta}{\isacharprime}{\kern0pt}}{\isasymrbrakk}\ {\isasymLongrightarrow}\ \isaconst{rim{\isacharunderscore}{\kern0pt}host{\isachardot}{\kern0pt}rim{\isacharunderscore}{\kern0pt}KTb}\ \isavar{ent}\ \isavar{imp}\ \isavar{{\isasymDelta}}\ {\isacharparenleft}{\kern0pt}\isaconst{gms{\isacharunderscore}{\kern0pt}subT}\ \isavar{{\isasymsigma}}\ \isavar{Y}{\isacharparenright}{\kern0pt}}%
}%
\SNIP{Hybrids-Paper-Statements:thm:rim-KZ-of-ez+1-0}{%
\isakeywordONE{thm}\isamarkupfalse%
\ rim{\isacharunderscore}{\kern0pt}KZ{\isacharunderscore}{\kern0pt}of{\isacharunderscore}{\kern0pt}ez%
\isanewline%
}%
\SNIP{Hybrids-Paper-Statements:thm:rim-KZ-of-ez+1-1}{%
\isa{{\isasymlbrakk}\isaconst{rim{\isacharunderscore}{\kern0pt}host}\ \isavar{W}\ \isavar{HS}\ \isavar{ent}\ \isavar{adm}\ \isavar{imp}{\isacharsemicolon}{\kern0pt}\ \isaconst{rim{\isacharunderscore}{\kern0pt}host{\isachardot}{\kern0pt}rim{\isacharunderscore}{\kern0pt}sEE}\ \isavar{ent}\ \isavar{adm}\ \isavar{imp}\ {\isacharparenleft}{\kern0pt}\isavar{Zm}\ {\isacharhash}{\kern0pt}\ \isaconst{gmsNat}\ {\isacharhash}{\kern0pt}\ \isavar{{\isasymDelta}}{\isacharparenright}{\kern0pt}\ \isavar{z}\ \isavar{z{\isacharprime}{\kern0pt}}\ \isavar{Wt}{\isasymrbrakk}\ {\isasymLongrightarrow}\ \isaconst{rim{\isacharunderscore}{\kern0pt}host{\isachardot}{\kern0pt}rim{\isacharunderscore}{\kern0pt}KT}\ \isavar{ent}\ \isavar{adm}\ \isavar{imp}\ {\isacharparenleft}{\kern0pt}\isaconst{gmsNat}\ {\isacharhash}{\kern0pt}\ \isavar{{\isasymDelta}}{\isacharparenright}{\kern0pt}\ \isavar{Zm}}%
}%
\SNIP{Hybrids-Paper-Statements:thm:rim-N01-E+1-0}{%
\isakeywordONE{thm}\isamarkupfalse%
\ rim{\isacharunderscore}{\kern0pt}N{\isadigit{0}}{\isadigit{1}}{\isacharunderscore}{\kern0pt}E%
\isanewline%
}%
\SNIP{Hybrids-Paper-Statements:thm:rim-N01-E+1-1}{%
\isa{{\isasymlbrakk}\isaconst{rim{\isacharunderscore}{\kern0pt}host}\ \isavar{W}\ \isavar{HS}\ \isavar{ent}\ \isavar{adm}\ \isavar{imp}{\isacharsemicolon}{\kern0pt}\ \isavar{ent}\ \isavar{{\isasymTheta}}\ {\isacharparenleft}{\kern0pt}\isaconst{rga{\isachardot}{\kern0pt}dper}\ \isaconst{DN}\ {\isacharparenleft}{\kern0pt}\isaconst{rga{\isachardot}{\kern0pt}cmNum}\ \isactrlbold {\isadigit{0}}{\isacharparenright}{\kern0pt}\ {\isacharparenleft}{\kern0pt}\isaconst{rga{\isachardot}{\kern0pt}cmApp}\ \isaconst{rga{\isachardot}{\kern0pt}cmSuc}\ {\isacharparenleft}{\kern0pt}\isaconst{rga{\isachardot}{\kern0pt}cmNum}\ \isactrlbold {\isadigit{0}}{\isacharparenright}{\kern0pt}{\isacharparenright}{\kern0pt}{\isacharparenright}{\kern0pt}{\isacharsemicolon}{\kern0pt}\ \isavar{W}\ \isavar{c}{\isasymrbrakk}\ {\isasymLongrightarrow}\ \isavar{ent}\ \isavar{{\isasymTheta}}\ \isavar{c}}%
}%
\SNIP{Hybrids-Paper-Statements:thm:rim-Rel-L+1-0}{%
\isakeywordONE{thm}\isamarkupfalse%
\ rim{\isacharunderscore}{\kern0pt}Rel{\isacharunderscore}{\kern0pt}L%
\isanewline%
}%
\SNIP{Hybrids-Paper-Statements:thm:rim-Rel-L+1-1}{%
\isa{{\isasymlbrakk}\isaconst{rim{\isacharunderscore}{\kern0pt}host}\ \isavar{W}\ \isavar{HS}\ \isavar{ent}\ \isavar{adm}\ \isavar{imp}{\isacharsemicolon}{\kern0pt}\ \isaconst{rim{\isacharunderscore}{\kern0pt}host{\isachardot}{\kern0pt}rim{\isacharunderscore}{\kern0pt}Rel}\ \isavar{ent}\ \isavar{imp}\ \isavar{{\isasymTheta}}\ \isavar{{\isasymDelta}}\ \isavar{{\isasymtau}}\ \isavar{{\isasymrho}}\ \isavar{{\isasymtau}{\isacharprime}{\kern0pt}}\ \isavar{{\isasymrho}{\isacharprime}{\kern0pt}}{\isacharsemicolon}{\kern0pt}\ {\isasymAnd}\isabound{{\isasymphi}}{\isachardot}{\kern0pt}\ \isavar{ent}\ \isavar{{\isasymTheta}}\ \isabound{{\isasymphi}}\ {\isasymLongrightarrow}\ \isavar{ent}\ \isavar{{\isasymTheta}{\isacharprime}{\kern0pt}}\ {\isacharparenleft}{\kern0pt}\isaconst{lift}\ {\isadigit{0}}\ \isavar{k}\ \isabound{{\isasymphi}}{\isacharparenright}{\kern0pt}{\isasymrbrakk}\ {\isasymLongrightarrow}\ \isaconst{rim{\isacharunderscore}{\kern0pt}host{\isachardot}{\kern0pt}rim{\isacharunderscore}{\kern0pt}Rel}\ \isavar{ent}\ \isavar{imp}\ \isavar{{\isasymTheta}{\isacharprime}{\kern0pt}}\ \isavar{{\isasymDelta}}\ \isavar{{\isasymtau}}\ {\isacharparenleft}{\kern0pt}\isaconst{map}\ {\isacharparenleft}{\kern0pt}\isaconst{lift}\ {\isadigit{0}}\ \isavar{k}{\isacharparenright}{\kern0pt}\ \isavar{{\isasymrho}}{\isacharparenright}{\kern0pt}\ \isavar{{\isasymtau}{\isacharprime}{\kern0pt}}\ {\isacharparenleft}{\kern0pt}\isaconst{map}\ {\isacharparenleft}{\kern0pt}\isaconst{lift}\ {\isadigit{0}}\ \isavar{k}{\isacharparenright}{\kern0pt}\ \isavar{{\isasymrho}{\isacharprime}{\kern0pt}}{\isacharparenright}{\kern0pt}}%
}%
\SNIP{Hybrids-Paper-Statements:thm:rim-Rel-NatCons+1-0}{%
\isakeywordONE{thm}\isamarkupfalse%
\ rim{\isacharunderscore}{\kern0pt}Rel{\isacharunderscore}{\kern0pt}NatCons%
\isanewline%
}%
\SNIP{Hybrids-Paper-Statements:thm:rim-Rel-NatCons+1-1}{%
\isa{{\isasymlbrakk}\isaconst{rim{\isacharunderscore}{\kern0pt}host}\ \isavar{W}\ \isavar{HS}\ \isavar{ent}\ \isavar{adm}\ \isavar{imp}{\isacharsemicolon}{\kern0pt}\ \isaconst{rim{\isacharunderscore}{\kern0pt}host{\isachardot}{\kern0pt}rim{\isacharunderscore}{\kern0pt}RelP}\ \isavar{ent}\ \isavar{imp}\ \isavar{{\isasymTheta}}\ \isavar{{\isasymDelta}}\ \isavar{{\isasymtau}}\ \isavar{{\isasymrho}}\ \isavar{{\isasymtau}{\isacharprime}{\kern0pt}}\ \isavar{{\isasymrho}{\isacharprime}{\kern0pt}}{\isacharsemicolon}{\kern0pt}\ \isaconst{rim{\isacharunderscore}{\kern0pt}kit{\isachardot}{\kern0pt}rim{\isacharunderscore}{\kern0pt}envN}\ \isavar{ent}\ \isavar{{\isasymTheta}}\ \isavar{{\isasymrho}}{\isacharsemicolon}{\kern0pt}\ \isaconst{rim{\isacharunderscore}{\kern0pt}kit{\isachardot}{\kern0pt}rim{\isacharunderscore}{\kern0pt}envN}\ \isavar{ent}\ \isavar{{\isasymTheta}}\ \isavar{{\isasymrho}{\isacharprime}{\kern0pt}}{\isacharsemicolon}{\kern0pt}\ \isavar{ent}\ \isavar{{\isasymTheta}}\ {\isacharparenleft}{\kern0pt}\isaconst{rga{\isachardot}{\kern0pt}dper}\ \isaconst{DN}\ {\isacharparenleft}{\kern0pt}\isaconst{rga{\isachardot}{\kern0pt}gmkC}\ {\isacharparenleft}{\kern0pt}\isavar{{\isasymsigma}}\ {\isadigit{0}}{\isacharparenright}{\kern0pt}\ \isavar{{\isasymrho}}{\isacharparenright}{\kern0pt}\ {\isacharparenleft}{\kern0pt}\isaconst{rga{\isachardot}{\kern0pt}gmkC}\ {\isacharparenleft}{\kern0pt}\isavar{{\isasymsigma}{\isacharprime}{\kern0pt}}\ {\isadigit{0}}{\isacharparenright}{\kern0pt}\ \isavar{{\isasymrho}{\isacharprime}{\kern0pt}}{\isacharparenright}{\kern0pt}{\isacharparenright}{\kern0pt}{\isacharsemicolon}{\kern0pt}\ \isaconst{rim{\isacharunderscore}{\kern0pt}host{\isachardot}{\kern0pt}rim{\isacharunderscore}{\kern0pt}RelP}\ \isavar{ent}\ \isavar{imp}\ \isavar{{\isasymTheta}}\ \isavar{{\isasymDelta}}\ {\isacharparenleft}{\kern0pt}{\isasymlambda}\isabound{j}{\isachardot}{\kern0pt}\ \isavar{{\isasymsigma}}\ {\isacharparenleft}{\kern0pt}\isaconst{Suc}\ \isabound{j}{\isacharparenright}{\kern0pt}{\isacharparenright}{\kern0pt}\ \isavar{{\isasymrho}}\ {\isacharparenleft}{\kern0pt}{\isasymlambda}\isabound{j}{\isachardot}{\kern0pt}\ \isavar{{\isasymsigma}{\isacharprime}{\kern0pt}}\ {\isacharparenleft}{\kern0pt}\isaconst{Suc}\ \isabound{j}{\isacharparenright}{\kern0pt}{\isacharparenright}{\kern0pt}\ \isavar{{\isasymrho}{\isacharprime}{\kern0pt}}\ {\isacharequal}{\kern0pt}\ \isaconst{rim{\isacharunderscore}{\kern0pt}host{\isachardot}{\kern0pt}rim{\isacharunderscore}{\kern0pt}RelP}\ \isavar{ent}\ \isavar{imp}\ \isavar{{\isasymTheta}}\ \isavar{{\isasymDelta}}\ \isavar{{\isasymtau}}\ \isavar{{\isasymrho}}\ \isavar{{\isasymtau}{\isacharprime}{\kern0pt}}\ \isavar{{\isasymrho}{\isacharprime}{\kern0pt}}{\isasymrbrakk}\ {\isasymLongrightarrow}\ \isaconst{rim{\isacharunderscore}{\kern0pt}host{\isachardot}{\kern0pt}rim{\isacharunderscore}{\kern0pt}Rel}\ \isavar{ent}\ \isavar{imp}\ \isavar{{\isasymTheta}}\ {\isacharparenleft}{\kern0pt}\isaconst{gmsNat}\ {\isacharhash}{\kern0pt}\ \isavar{{\isasymDelta}}{\isacharparenright}{\kern0pt}\ \isavar{{\isasymsigma}}\ \isavar{{\isasymrho}}\ \isavar{{\isasymsigma}{\isacharprime}{\kern0pt}}\ \isavar{{\isasymrho}{\isacharprime}{\kern0pt}}}%
}%
\SNIP{Hybrids-Paper-Statements:thm:rim-Rel-ZInl+1-0}{%
\isakeywordONE{thm}\isamarkupfalse%
\ rim{\isacharunderscore}{\kern0pt}Rel{\isacharunderscore}{\kern0pt}ZInl%
\isanewline%
}%
\SNIP{Hybrids-Paper-Statements:thm:rim-Rel-ZInl+1-1}{%
\isa{{\isasymlbrakk}\isaconst{rim{\isacharunderscore}{\kern0pt}host}\ \isavar{W}\ \isavar{HS}\ \isavar{ent}\ \isavar{adm}\ \isavar{imp}{\isacharsemicolon}{\kern0pt}\ \isaconst{rim{\isacharunderscore}{\kern0pt}host{\isachardot}{\kern0pt}rim{\isacharunderscore}{\kern0pt}KT}\ \isavar{ent}\ \isavar{adm}\ \isavar{imp}\ \isavar{{\isasymDelta}}\ \isavar{X}{\isacharsemicolon}{\kern0pt}\ \isaconst{rim{\isacharunderscore}{\kern0pt}host{\isachardot}{\kern0pt}rim{\isacharunderscore}{\kern0pt}Rel}\ \isavar{ent}\ \isavar{imp}\ \isavar{{\isasymTheta}}\ \isavar{{\isasymDelta}}\ \isavar{{\isasymtau}}\ \isavar{{\isasymrho}}\ \isavar{{\isasymtau}}\ \isavar{{\isasymrho}}{\isacharsemicolon}{\kern0pt}\ \isavar{ent}\ \isavar{{\isasymTheta}}\ {\isacharparenleft}{\kern0pt}\isavar{w}\ \isactrlbold N{\isacharparenright}{\kern0pt}{\isacharsemicolon}{\kern0pt}\ \isavar{ent}\ \isavar{{\isasymTheta}}\ {\isacharparenleft}{\kern0pt}\isaconst{rga{\isachardot}{\kern0pt}cmVal}\ {\isacharparenleft}{\kern0pt}\isaconst{rga{\isachardot}{\kern0pt}dfP{\isadigit{0}}}\ \isavar{w}{\isacharparenright}{\kern0pt}\ \isactrlbold {\isadigit{0}}{\isacharparenright}{\kern0pt}{\isacharsemicolon}{\kern0pt}\ \isavar{ent}\ \isavar{{\isasymTheta}}\ {\isacharparenleft}{\kern0pt}\isaconst{rim{\isacharunderscore}{\kern0pt}per}\ \isavar{imp}\ \isavar{X}\ \isavar{{\isasymtau}}\ \isavar{{\isasymrho}}\ {\isacharparenleft}{\kern0pt}\isaconst{rga{\isachardot}{\kern0pt}dfP{\isadigit{1}}}\ \isavar{w}{\isacharparenright}{\kern0pt}\ {\isacharparenleft}{\kern0pt}\isaconst{rga{\isachardot}{\kern0pt}dfP{\isadigit{1}}}\ \isavar{w}{\isacharparenright}{\kern0pt}{\isacharparenright}{\kern0pt}{\isacharsemicolon}{\kern0pt}\ \isaconst{rga{\isachardot}{\kern0pt}gmkC}\ \isavar{sv}\ \isavar{{\isasymrho}}\ {\isacharequal}{\kern0pt}\ \isavar{w}{\isasymrbrakk}\ {\isasymLongrightarrow}\ \isaconst{rim{\isacharunderscore}{\kern0pt}host{\isachardot}{\kern0pt}rim{\isacharunderscore}{\kern0pt}Rel}\ \isavar{ent}\ \isavar{imp}\ \isavar{{\isasymTheta}}\ {\isacharparenleft}{\kern0pt}\isaconst{gmsPlus}\ \isavar{X}\ \isavar{Y}\ {\isacharhash}{\kern0pt}\ \isavar{{\isasymDelta}}{\isacharparenright}{\kern0pt}\ {\isacharparenleft}{\kern0pt}\isaconst{case{\isacharunderscore}{\kern0pt}nat}\ {\isacharparenleft}{\kern0pt}\isaconst{gmsInl}\ {\isacharparenleft}{\kern0pt}\isaconst{gmsV}\ {\isadigit{0}}{\isacharparenright}{\kern0pt}{\isacharparenright}{\kern0pt}\ {\isacharparenleft}{\kern0pt}{\isasymlambda}\isabound{i}{\isachardot}{\kern0pt}\ \isaconst{gms{\isacharunderscore}{\kern0pt}liftO}\ {\isacharparenleft}{\kern0pt}\isavar{{\isasymtau}}\ \isabound{i}{\isacharparenright}{\kern0pt}{\isacharparenright}{\kern0pt}{\isacharparenright}{\kern0pt}\ {\isacharparenleft}{\kern0pt}\isaconst{rga{\isachardot}{\kern0pt}dfP{\isadigit{1}}}\ \isavar{w}\ {\isacharhash}{\kern0pt}\ \isavar{{\isasymrho}}{\isacharparenright}{\kern0pt}\ {\isacharparenleft}{\kern0pt}\isaconst{case{\isacharunderscore}{\kern0pt}nat}\ \isavar{sv}\ \isavar{{\isasymtau}}{\isacharparenright}{\kern0pt}\ \isavar{{\isasymrho}}}%
}%
\SNIP{Hybrids-Paper-Statements:thm:rim-Rel-ZInr+1-0}{%
\isakeywordONE{thm}\isamarkupfalse%
\ rim{\isacharunderscore}{\kern0pt}Rel{\isacharunderscore}{\kern0pt}ZInr%
\isanewline%
}%
\SNIP{Hybrids-Paper-Statements:thm:rim-Rel-ZInr+1-1}{%
\isa{{\isasymlbrakk}\isaconst{rim{\isacharunderscore}{\kern0pt}host}\ \isavar{W}\ \isavar{HS}\ \isavar{ent}\ \isavar{adm}\ \isavar{imp}{\isacharsemicolon}{\kern0pt}\ \isaconst{rim{\isacharunderscore}{\kern0pt}host{\isachardot}{\kern0pt}rim{\isacharunderscore}{\kern0pt}KT}\ \isavar{ent}\ \isavar{adm}\ \isavar{imp}\ \isavar{{\isasymDelta}}\ \isavar{Y}{\isacharsemicolon}{\kern0pt}\ \isaconst{rim{\isacharunderscore}{\kern0pt}host{\isachardot}{\kern0pt}rim{\isacharunderscore}{\kern0pt}Rel}\ \isavar{ent}\ \isavar{imp}\ \isavar{{\isasymTheta}}\ \isavar{{\isasymDelta}}\ \isavar{{\isasymtau}}\ \isavar{{\isasymrho}}\ \isavar{{\isasymtau}}\ \isavar{{\isasymrho}}{\isacharsemicolon}{\kern0pt}\ \isavar{ent}\ \isavar{{\isasymTheta}}\ {\isacharparenleft}{\kern0pt}\isavar{w}\ \isactrlbold N{\isacharparenright}{\kern0pt}{\isacharsemicolon}{\kern0pt}\ \isavar{ent}\ \isavar{{\isasymTheta}}\ {\isacharparenleft}{\kern0pt}\isaconst{rga{\isachardot}{\kern0pt}cmVal}\ {\isacharparenleft}{\kern0pt}\isaconst{rga{\isachardot}{\kern0pt}dfP{\isadigit{0}}}\ \isavar{w}{\isacharparenright}{\kern0pt}\ {\isacharparenleft}{\kern0pt}\isactrlbold S\ \isactrlbold {\isadigit{0}}{\isacharparenright}{\kern0pt}{\isacharparenright}{\kern0pt}{\isacharsemicolon}{\kern0pt}\ \isavar{ent}\ \isavar{{\isasymTheta}}\ {\isacharparenleft}{\kern0pt}\isaconst{rim{\isacharunderscore}{\kern0pt}per}\ \isavar{imp}\ \isavar{Y}\ \isavar{{\isasymtau}}\ \isavar{{\isasymrho}}\ {\isacharparenleft}{\kern0pt}\isaconst{rga{\isachardot}{\kern0pt}dfP{\isadigit{1}}}\ \isavar{w}{\isacharparenright}{\kern0pt}\ {\isacharparenleft}{\kern0pt}\isaconst{rga{\isachardot}{\kern0pt}dfP{\isadigit{1}}}\ \isavar{w}{\isacharparenright}{\kern0pt}{\isacharparenright}{\kern0pt}{\isacharsemicolon}{\kern0pt}\ \isaconst{rga{\isachardot}{\kern0pt}gmkC}\ \isavar{sv}\ \isavar{{\isasymrho}}\ {\isacharequal}{\kern0pt}\ \isavar{w}{\isasymrbrakk}\ {\isasymLongrightarrow}\ \isaconst{rim{\isacharunderscore}{\kern0pt}host{\isachardot}{\kern0pt}rim{\isacharunderscore}{\kern0pt}Rel}\ \isavar{ent}\ \isavar{imp}\ \isavar{{\isasymTheta}}\ {\isacharparenleft}{\kern0pt}\isaconst{gmsPlus}\ \isavar{X}\ \isavar{Y}\ {\isacharhash}{\kern0pt}\ \isavar{{\isasymDelta}}{\isacharparenright}{\kern0pt}\ {\isacharparenleft}{\kern0pt}\isaconst{case{\isacharunderscore}{\kern0pt}nat}\ {\isacharparenleft}{\kern0pt}\isaconst{gmsInr}\ {\isacharparenleft}{\kern0pt}\isaconst{gmsV}\ {\isadigit{0}}{\isacharparenright}{\kern0pt}{\isacharparenright}{\kern0pt}\ {\isacharparenleft}{\kern0pt}{\isasymlambda}\isabound{i}{\isachardot}{\kern0pt}\ \isaconst{gms{\isacharunderscore}{\kern0pt}liftO}\ {\isacharparenleft}{\kern0pt}\isavar{{\isasymtau}}\ \isabound{i}{\isacharparenright}{\kern0pt}{\isacharparenright}{\kern0pt}{\isacharparenright}{\kern0pt}\ {\isacharparenleft}{\kern0pt}\isaconst{rga{\isachardot}{\kern0pt}dfP{\isadigit{1}}}\ \isavar{w}\ {\isacharhash}{\kern0pt}\ \isavar{{\isasymrho}}{\isacharparenright}{\kern0pt}\ {\isacharparenleft}{\kern0pt}\isaconst{case{\isacharunderscore}{\kern0pt}nat}\ \isavar{sv}\ \isavar{{\isasymtau}}{\isacharparenright}{\kern0pt}\ \isavar{{\isasymrho}}}%
}%
\SNIP{Hybrids-Paper-Statements:thm:rim-Rel-ZPair+1-0}{%
\isakeywordONE{thm}\isamarkupfalse%
\ rim{\isacharunderscore}{\kern0pt}Rel{\isacharunderscore}{\kern0pt}ZPair%
\isanewline%
}%
\SNIP{Hybrids-Paper-Statements:thm:rim-Rel-ZPair+1-1}{%
\isa{{\isasymlbrakk}\isaconst{rim{\isacharunderscore}{\kern0pt}host}\ \isavar{W}\ \isavar{HS}\ \isavar{ent}\ \isavar{adm}\ \isavar{imp}{\isacharsemicolon}{\kern0pt}\ \isaconst{rim{\isacharunderscore}{\kern0pt}host{\isachardot}{\kern0pt}rim{\isacharunderscore}{\kern0pt}KT}\ \isavar{ent}\ \isavar{adm}\ \isavar{imp}\ \isavar{{\isasymDelta}}\ \isavar{A}{\isacharsemicolon}{\kern0pt}\ \isaconst{rim{\isacharunderscore}{\kern0pt}host{\isachardot}{\kern0pt}rim{\isacharunderscore}{\kern0pt}KT}\ \isavar{ent}\ \isavar{adm}\ \isavar{imp}\ {\isacharparenleft}{\kern0pt}\isavar{A}\ {\isacharhash}{\kern0pt}\ \isavar{{\isasymDelta}}{\isacharparenright}{\kern0pt}\ \isavar{B}{\isacharsemicolon}{\kern0pt}\ \isaconst{rim{\isacharunderscore}{\kern0pt}host{\isachardot}{\kern0pt}rim{\isacharunderscore}{\kern0pt}Rel}\ \isavar{ent}\ \isavar{imp}\ \isavar{{\isasymTheta}}\ \isavar{{\isasymDelta}}\ \isavar{{\isasymtau}}\ \isavar{{\isasymrho}}\ \isavar{{\isasymtau}}\ \isavar{{\isasymrho}}{\isacharsemicolon}{\kern0pt}\ \isavar{ent}\ \isavar{{\isasymTheta}}\ {\isacharparenleft}{\kern0pt}\isaconst{rim{\isacharunderscore}{\kern0pt}per}\ \isavar{imp}\ {\isacharparenleft}{\kern0pt}\isaconst{gmsSig}\ \isavar{A}\ \isavar{B}{\isacharparenright}{\kern0pt}\ \isavar{{\isasymtau}}\ \isavar{{\isasymrho}}\ \isavar{w}\ \isavar{w{\isacharprime}{\kern0pt}}{\isacharparenright}{\kern0pt}{\isacharsemicolon}{\kern0pt}\ \isavar{ent}\ \isavar{{\isasymTheta}}\ {\isacharparenleft}{\kern0pt}\isavar{w}\ \isactrlbold N{\isacharparenright}{\kern0pt}{\isacharsemicolon}{\kern0pt}\ \isavar{ent}\ \isavar{{\isasymTheta}}\ {\isacharparenleft}{\kern0pt}\isavar{w{\isacharprime}{\kern0pt}}\ \isactrlbold N{\isacharparenright}{\kern0pt}{\isacharsemicolon}{\kern0pt}\ \isaconst{rga{\isachardot}{\kern0pt}gmkC}\ \isavar{sv}\ \isavar{{\isasymrho}}\ {\isacharequal}{\kern0pt}\ \isavar{w{\isacharprime}{\kern0pt}}{\isasymrbrakk}\ {\isasymLongrightarrow}\ \isaconst{rim{\isacharunderscore}{\kern0pt}host{\isachardot}{\kern0pt}rim{\isacharunderscore}{\kern0pt}Rel}\ \isavar{ent}\ \isavar{imp}\ \isavar{{\isasymTheta}}\ {\isacharparenleft}{\kern0pt}\isaconst{gmsSig}\ \isavar{A}\ \isavar{B}\ {\isacharhash}{\kern0pt}\ \isavar{{\isasymDelta}}{\isacharparenright}{\kern0pt}\ {\isacharparenleft}{\kern0pt}\isaconst{case{\isacharunderscore}{\kern0pt}nat}\ {\isacharparenleft}{\kern0pt}\isaconst{gmsPair}\ {\isacharparenleft}{\kern0pt}\isaconst{gmsV}\ {\isacharparenleft}{\kern0pt}\isaconst{Suc}\ {\isadigit{0}}{\isacharparenright}{\kern0pt}{\isacharparenright}{\kern0pt}\ {\isacharparenleft}{\kern0pt}\isaconst{gmsV}\ {\isadigit{0}}{\isacharparenright}{\kern0pt}{\isacharparenright}{\kern0pt}\ {\isacharparenleft}{\kern0pt}{\isasymlambda}\isabound{i}{\isachardot}{\kern0pt}\ \isaconst{gms{\isacharunderscore}{\kern0pt}liftO}\ {\isacharparenleft}{\kern0pt}\isaconst{gms{\isacharunderscore}{\kern0pt}liftO}\ {\isacharparenleft}{\kern0pt}\isavar{{\isasymtau}}\ \isabound{i}{\isacharparenright}{\kern0pt}{\isacharparenright}{\kern0pt}{\isacharparenright}{\kern0pt}{\isacharparenright}{\kern0pt}\ {\isacharparenleft}{\kern0pt}\isaconst{rga{\isachardot}{\kern0pt}dfP{\isadigit{1}}}\ \isavar{w}\ {\isacharhash}{\kern0pt}\ \isaconst{rga{\isachardot}{\kern0pt}dfP{\isadigit{0}}}\ \isavar{w}\ {\isacharhash}{\kern0pt}\ \isavar{{\isasymrho}}{\isacharparenright}{\kern0pt}\ {\isacharparenleft}{\kern0pt}\isaconst{case{\isacharunderscore}{\kern0pt}nat}\ \isavar{sv}\ \isavar{{\isasymtau}}{\isacharparenright}{\kern0pt}\ \isavar{{\isasymrho}}}%
}%
\SNIP{Hybrids-Paper-Statements:thm:rim-Rel-inst+1-0}{%
\isakeywordONE{thm}\isamarkupfalse%
\ rim{\isacharunderscore}{\kern0pt}Rel{\isacharunderscore}{\kern0pt}inst%
\isanewline%
}%
\SNIP{Hybrids-Paper-Statements:thm:rim-Rel-inst+1-1}{%
\isa{{\isasymlbrakk}\isaconst{rim{\isacharunderscore}{\kern0pt}host}\ \isavar{W}\ \isavar{HS}\ \isavar{ent}\ \isavar{adm}\ \isavar{imp}{\isacharsemicolon}{\kern0pt}\ \isaconst{rim{\isacharunderscore}{\kern0pt}host{\isachardot}{\kern0pt}rim{\isacharunderscore}{\kern0pt}KTb}\ \isavar{ent}\ \isavar{imp}\ \isavar{{\isasymDelta}}\ \isavar{X}{\isacharsemicolon}{\kern0pt}\ \isaconst{rim{\isacharunderscore}{\kern0pt}host{\isachardot}{\kern0pt}rim{\isacharunderscore}{\kern0pt}Rel}\ \isavar{ent}\ \isavar{imp}\ \isavar{{\isasymTheta}}\ \isavar{{\isasymDelta}}\ \isavar{{\isasymtau}}\ \isavar{{\isasymrho}}\ \isavar{{\isasymtau}}\ \isavar{{\isasymrho}}{\isacharsemicolon}{\kern0pt}\ \isavar{ent}\ \isavar{{\isasymTheta}}\ {\isacharparenleft}{\kern0pt}\isaconst{rim{\isacharunderscore}{\kern0pt}per}\ \isavar{imp}\ \isavar{X}\ \isavar{{\isasymtau}}\ \isavar{{\isasymrho}}\ {\isacharparenleft}{\kern0pt}\isaconst{rga{\isachardot}{\kern0pt}gmkC}\ {\isacharparenleft}{\kern0pt}\isaconst{gms{\isacharunderscore}{\kern0pt}subO}\ \isavar{{\isasymtau}}\ \isavar{x}{\isacharparenright}{\kern0pt}\ \isavar{{\isasymrho}}{\isacharparenright}{\kern0pt}\ {\isacharparenleft}{\kern0pt}\isaconst{rga{\isachardot}{\kern0pt}gmkC}\ {\isacharparenleft}{\kern0pt}\isaconst{gms{\isacharunderscore}{\kern0pt}subO}\ \isavar{{\isasymtau}}\ \isavar{x}{\isacharparenright}{\kern0pt}\ \isavar{{\isasymrho}}{\isacharparenright}{\kern0pt}{\isacharparenright}{\kern0pt}{\isasymrbrakk}\ {\isasymLongrightarrow}\ \isaconst{rim{\isacharunderscore}{\kern0pt}host{\isachardot}{\kern0pt}rim{\isacharunderscore}{\kern0pt}Rel}\ \isavar{ent}\ \isavar{imp}\ \isavar{{\isasymTheta}}\ {\isacharparenleft}{\kern0pt}\isavar{X}\ {\isacharhash}{\kern0pt}\ \isavar{{\isasymDelta}}{\isacharparenright}{\kern0pt}\ {\isacharparenleft}{\kern0pt}\isaconst{gms{\isacharunderscore}{\kern0pt}upS}\ \isavar{{\isasymtau}}{\isacharparenright}{\kern0pt}\ {\isacharparenleft}{\kern0pt}\isaconst{rga{\isachardot}{\kern0pt}gmkC}\ {\isacharparenleft}{\kern0pt}\isaconst{gms{\isacharunderscore}{\kern0pt}subO}\ \isavar{{\isasymtau}}\ \isavar{x}{\isacharparenright}{\kern0pt}\ \isavar{{\isasymrho}}\ {\isacharhash}{\kern0pt}\ \isavar{{\isasymrho}}{\isacharparenright}{\kern0pt}\ {\isacharparenleft}{\kern0pt}\isaconst{case{\isacharunderscore}{\kern0pt}nat}\ {\isacharparenleft}{\kern0pt}\isaconst{gms{\isacharunderscore}{\kern0pt}subO}\ \isavar{{\isasymtau}}\ \isavar{x}{\isacharparenright}{\kern0pt}\ \isavar{{\isasymtau}}{\isacharparenright}{\kern0pt}\ \isavar{{\isasymrho}}}%
}%
\SNIP{Hybrids-Paper-Statements:thm:rim-Rel-props+1-0}{%
\isakeywordONE{thm}\isamarkupfalse%
\ rim{\isacharunderscore}{\kern0pt}Rel{\isacharunderscore}{\kern0pt}props%
\isanewline%
}%
\SNIP{Hybrids-Paper-Statements:thm:rim-Rel-props+1-1}{%
\isa{{\isasymlbrakk}\isaconst{rim{\isacharunderscore}{\kern0pt}host}\ \isavar{W}\ \isavar{HS}\ \isavar{ent}\ \isavar{adm}\ \isavar{imp}{\isacharsemicolon}{\kern0pt}\ \isaconst{rim{\isacharunderscore}{\kern0pt}host{\isachardot}{\kern0pt}rim{\isacharunderscore}{\kern0pt}KC}\ \isavar{ent}\ \isavar{adm}\ \isavar{imp}\ \isavar{{\isasymDelta}}{\isacharsemicolon}{\kern0pt}\ \isaconst{rim{\isacharunderscore}{\kern0pt}host{\isachardot}{\kern0pt}rim{\isacharunderscore}{\kern0pt}Rel}\ \isavar{ent}\ \isavar{imp}\ \isavar{{\isasymTheta}}\ \isavar{{\isasymDelta}}\ \isavar{{\isasymtau}}\ \isavar{{\isasymrho}}\ \isavar{{\isasymtau}{\isacharprime}{\kern0pt}}\ \isavar{{\isasymrho}{\isacharprime}{\kern0pt}}{\isasymrbrakk}\ {\isasymLongrightarrow}\ \isaconst{rim{\isacharunderscore}{\kern0pt}host{\isachardot}{\kern0pt}rim{\isacharunderscore}{\kern0pt}Rel}\ \isavar{ent}\ \isavar{imp}\ \isavar{{\isasymTheta}}\ \isavar{{\isasymDelta}}\ \isavar{{\isasymtau}{\isacharprime}{\kern0pt}}\ \isavar{{\isasymrho}{\isacharprime}{\kern0pt}}\ \isavar{{\isasymtau}}\ \isavar{{\isasymrho}}\ {\isasymand}\ \isaconst{rim{\isacharunderscore}{\kern0pt}host{\isachardot}{\kern0pt}rim{\isacharunderscore}{\kern0pt}Rel}\ \isavar{ent}\ \isavar{imp}\ \isavar{{\isasymTheta}}\ \isavar{{\isasymDelta}}\ \isavar{{\isasymtau}}\ \isavar{{\isasymrho}}\ \isavar{{\isasymtau}}\ \isavar{{\isasymrho}}\ {\isasymand}\ \isaconst{rim{\isacharunderscore}{\kern0pt}host{\isachardot}{\kern0pt}rim{\isacharunderscore}{\kern0pt}Rel}\ \isavar{ent}\ \isavar{imp}\ \isavar{{\isasymTheta}}\ \isavar{{\isasymDelta}}\ \isavar{{\isasymtau}{\isacharprime}{\kern0pt}}\ \isavar{{\isasymrho}{\isacharprime}{\kern0pt}}\ \isavar{{\isasymtau}{\isacharprime}{\kern0pt}}\ \isavar{{\isasymrho}{\isacharprime}{\kern0pt}}}%
}%
\SNIP{Hybrids-Paper-Statements:thm:rim-Rel-reflL+1-0}{%
\isakeywordONE{thm}\isamarkupfalse%
\ rim{\isacharunderscore}{\kern0pt}Rel{\isacharunderscore}{\kern0pt}reflL%
\isanewline%
}%
\SNIP{Hybrids-Paper-Statements:thm:rim-Rel-reflL+1-1}{%
\isa{{\isasymlbrakk}\isaconst{rim{\isacharunderscore}{\kern0pt}host}\ \isavar{W}\ \isavar{HS}\ \isavar{ent}\ \isavar{adm}\ \isavar{imp}{\isacharsemicolon}{\kern0pt}\ \isaconst{rim{\isacharunderscore}{\kern0pt}host{\isachardot}{\kern0pt}rim{\isacharunderscore}{\kern0pt}KC}\ \isavar{ent}\ \isavar{adm}\ \isavar{imp}\ \isavar{{\isasymDelta}}{\isacharsemicolon}{\kern0pt}\ \isaconst{rim{\isacharunderscore}{\kern0pt}host{\isachardot}{\kern0pt}rim{\isacharunderscore}{\kern0pt}Rel}\ \isavar{ent}\ \isavar{imp}\ \isavar{{\isasymTheta}}\ \isavar{{\isasymDelta}}\ \isavar{{\isasymtau}}\ \isavar{{\isasymrho}}\ \isavar{{\isasymtau}{\isacharprime}{\kern0pt}}\ \isavar{{\isasymrho}{\isacharprime}{\kern0pt}}{\isasymrbrakk}\ {\isasymLongrightarrow}\ \isaconst{rim{\isacharunderscore}{\kern0pt}host{\isachardot}{\kern0pt}rim{\isacharunderscore}{\kern0pt}Rel}\ \isavar{ent}\ \isavar{imp}\ \isavar{{\isasymTheta}}\ \isavar{{\isasymDelta}}\ \isavar{{\isasymtau}}\ \isavar{{\isasymrho}}\ \isavar{{\isasymtau}}\ \isavar{{\isasymrho}}}%
}%
\SNIP{Hybrids-Paper-Statements:thm:rim-Rel-up+1-0}{%
\isakeywordONE{thm}\isamarkupfalse%
\ rim{\isacharunderscore}{\kern0pt}Rel{\isacharunderscore}{\kern0pt}up%
\isanewline%
}%
\SNIP{Hybrids-Paper-Statements:thm:rim-Rel-up+1-1}{%
\isa{{\isasymlbrakk}\isaconst{rim{\isacharunderscore}{\kern0pt}host}\ \isavar{W}\ \isavar{HS}\ \isavar{ent}\ \isavar{adm}\ \isavar{imp}{\isacharsemicolon}{\kern0pt}\ \isaconst{rim{\isacharunderscore}{\kern0pt}host{\isachardot}{\kern0pt}rim{\isacharunderscore}{\kern0pt}Rel}\ \isavar{ent}\ \isavar{imp}\ \isavar{{\isasymTheta}}\ \isavar{{\isasymDelta}}\ \isavar{{\isasymtau}}\ \isavar{{\isasymrho}}\ \isavar{{\isasymtau}{\isacharprime}{\kern0pt}}\ \isavar{{\isasymrho}{\isacharprime}{\kern0pt}}{\isacharsemicolon}{\kern0pt}\ \isavar{ent}\ \isavar{{\isasymTheta}}\ {\isacharparenleft}{\kern0pt}\isaconst{rim{\isacharunderscore}{\kern0pt}per}\ \isavar{imp}\ \isavar{X}\ \isavar{{\isasymtau}}\ \isavar{{\isasymrho}}\ \isavar{x}\ \isavar{x{\isacharprime}{\kern0pt}}{\isacharparenright}{\kern0pt}{\isacharsemicolon}{\kern0pt}\ \isavar{ent}\ \isavar{{\isasymTheta}}\ {\isacharparenleft}{\kern0pt}\isavar{x}\ \isactrlbold N{\isacharparenright}{\kern0pt}{\isacharsemicolon}{\kern0pt}\ \isavar{ent}\ \isavar{{\isasymTheta}}\ {\isacharparenleft}{\kern0pt}\isavar{x{\isacharprime}{\kern0pt}}\ \isactrlbold N{\isacharparenright}{\kern0pt}{\isasymrbrakk}\ {\isasymLongrightarrow}\ \isaconst{rim{\isacharunderscore}{\kern0pt}host{\isachardot}{\kern0pt}rim{\isacharunderscore}{\kern0pt}Rel}\ \isavar{ent}\ \isavar{imp}\ \isavar{{\isasymTheta}}\ {\isacharparenleft}{\kern0pt}\isavar{X}\ {\isacharhash}{\kern0pt}\ \isavar{{\isasymDelta}}{\isacharparenright}{\kern0pt}\ {\isacharparenleft}{\kern0pt}\isaconst{gms{\isacharunderscore}{\kern0pt}upS}\ \isavar{{\isasymtau}}{\isacharparenright}{\kern0pt}\ {\isacharparenleft}{\kern0pt}\isavar{x}\ {\isacharhash}{\kern0pt}\ \isavar{{\isasymrho}}{\isacharparenright}{\kern0pt}\ {\isacharparenleft}{\kern0pt}\isaconst{gms{\isacharunderscore}{\kern0pt}upS}\ \isavar{{\isasymtau}{\isacharprime}{\kern0pt}}{\isacharparenright}{\kern0pt}\ {\isacharparenleft}{\kern0pt}\isavar{x{\isacharprime}{\kern0pt}}\ {\isacharhash}{\kern0pt}\ \isavar{{\isasymrho}{\isacharprime}{\kern0pt}}{\isacharparenright}{\kern0pt}}%
}%
\SNIP{Hybrids-Paper-Statements:thm:rim-SubR-inst+1-0}{%
\isakeywordONE{thm}\isamarkupfalse%
\ rim{\isacharunderscore}{\kern0pt}SubR{\isacharunderscore}{\kern0pt}inst%
\isanewline%
}%
\SNIP{Hybrids-Paper-Statements:thm:rim-SubR-inst+1-1}{%
\isa{{\isasymlbrakk}\isaconst{rim{\isacharunderscore}{\kern0pt}host}\ \isavar{W}\ \isavar{HS}\ \isavar{ent}\ \isavar{adm}\ \isavar{imp}{\isacharsemicolon}{\kern0pt}\ \isaconst{rim{\isacharunderscore}{\kern0pt}host{\isachardot}{\kern0pt}rim{\isacharunderscore}{\kern0pt}sE}\ \isavar{ent}\ \isavar{adm}\ \isavar{imp}\ \isavar{{\isasymDelta}}\ \isavar{x}\ \isavar{X}{\isasymrbrakk}\ {\isasymLongrightarrow}\ \isaconst{rim{\isacharunderscore}{\kern0pt}host{\isachardot}{\kern0pt}rim{\isacharunderscore}{\kern0pt}SubR}\ \isavar{ent}\ \isavar{imp}\ {\isacharparenleft}{\kern0pt}\isaconst{case{\isacharunderscore}{\kern0pt}nat}\ \isavar{x}\ \isaconst{gmsV}{\isacharparenright}{\kern0pt}\ \isavar{{\isasymDelta}}\ {\isacharparenleft}{\kern0pt}\isavar{X}\ {\isacharhash}{\kern0pt}\ \isavar{{\isasymDelta}}{\isacharparenright}{\kern0pt}}%
}%
\SNIP{Hybrids-Paper-Statements:thm:rim-SubR-wk+1-0}{%
\isakeywordONE{thm}\isamarkupfalse%
\ rim{\isacharunderscore}{\kern0pt}SubR{\isacharunderscore}{\kern0pt}wk%
\isanewline%
}%
\SNIP{Hybrids-Paper-Statements:thm:rim-SubR-wk+1-1}{%
\isa{\isaconst{rim{\isacharunderscore}{\kern0pt}host}\ \isavar{W}\ \isavar{HS}\ \isavar{ent}\ \isavar{adm}\ \isavar{imp}\ {\isasymLongrightarrow}\ \isaconst{rim{\isacharunderscore}{\kern0pt}host{\isachardot}{\kern0pt}rim{\isacharunderscore}{\kern0pt}SubR}\ \isavar{ent}\ \isavar{imp}\ {\isacharparenleft}{\kern0pt}{\isasymlambda}\isabound{j}{\isachardot}{\kern0pt}\ \isaconst{gmsV}\ {\isacharparenleft}{\kern0pt}\isaconst{Suc}\ \isabound{j}{\isacharparenright}{\kern0pt}{\isacharparenright}{\kern0pt}\ {\isacharparenleft}{\kern0pt}\isavar{Y}\ {\isacharhash}{\kern0pt}\ \isavar{{\isasymDelta}}{\isacharparenright}{\kern0pt}\ \isavar{{\isasymDelta}}}%
}%
\SNIP{Hybrids-Paper-Statements:thm:rim-adm-Dc+1-0}{%
\isakeywordONE{thm}\isamarkupfalse%
\ rim{\isacharunderscore}{\kern0pt}adm{\isacharunderscore}{\kern0pt}Dc%
\isanewline%
}%
\SNIP{Hybrids-Paper-Statements:thm:rim-adm-Dc+1-1}{%
\isa{{\isasymlbrakk}\isaconst{rim{\isacharunderscore}{\kern0pt}host}\ \isavar{W}\ \isavar{HS}\ \isavar{ent}\ \isavar{adm}\ \isavar{imp}{\isacharsemicolon}{\kern0pt}\ \isavar{adm}\ \isavar{A}{\isasymrbrakk}\ {\isasymLongrightarrow}\ \isavar{adm}\ {\isacharparenleft}{\kern0pt}\isaconst{rim{\isacharunderscore}{\kern0pt}Dc}\ {\isacharparenleft}{\kern0pt}\isaconst{gms{\isacharunderscore}{\kern0pt}subT}\ \isavar{{\isasymtau}}\ \isavar{A}{\isacharparenright}{\kern0pt}{\isacharparenright}{\kern0pt}}%
}%
\SNIP{Hybrids-Paper-Statements:thm:rim-ctx3-L+1-0}{%
\isakeywordONE{thm}\isamarkupfalse%
\ rim{\isacharunderscore}{\kern0pt}ctx{\isadigit{3}}{\isacharunderscore}{\kern0pt}L%
\isanewline%
}%
\SNIP{Hybrids-Paper-Statements:thm:rim-ctx3-L+1-1}{%
\isa{{\isasymlbrakk}\isaconst{rim{\isacharunderscore}{\kern0pt}host}\ \isavar{W}\ \isavar{HS}\ \isavar{ent}\ \isavar{adm}\ \isavar{imp}{\isacharsemicolon}{\kern0pt}\ \isavar{ent}\ \isavar{{\isasymGamma}}\ \isavar{{\isasymphi}}{\isasymrbrakk}\ {\isasymLongrightarrow}\ \isavar{ent}\ {\isacharparenleft}{\kern0pt}\isactrlbold v\isactrlsub {\isadigit{0}}\ \isactrlbold N\ {\isasymtriangleright}\ {\isasymupharpoonleft}{\isacharparenleft}{\kern0pt}\isactrlbold v\isactrlsub {\isadigit{0}}\ \isactrlbold N\ {\isasymtriangleright}\ {\isasymupharpoonleft}{\isacharparenleft}{\kern0pt}\isactrlbold v\isactrlsub {\isadigit{0}}\ \isactrlbold N\ {\isasymtriangleright}\ {\isasymupharpoonleft}\isavar{{\isasymGamma}}{\isacharparenright}{\kern0pt}{\isacharparenright}{\kern0pt}{\isacharparenright}{\kern0pt}\ {\isacharparenleft}{\kern0pt}\isaconst{lift}\ {\isadigit{0}}\ {\isadigit{3}}\ \isavar{{\isasymphi}}{\isacharparenright}{\kern0pt}}%
}%
\SNIP{Hybrids-Paper-Statements:thm:rim-ctx3-v+1-0}{%
\isakeywordONE{thm}\isamarkupfalse%
\ rim{\isacharunderscore}{\kern0pt}ctx{\isadigit{3}}{\isacharunderscore}{\kern0pt}v%
\isanewline%
}%
\SNIP{Hybrids-Paper-Statements:thm:rim-ctx3-v+1-1}{%
\isa{\isaconst{rim{\isacharunderscore}{\kern0pt}host}\ \isavar{W}\ \isavar{HS}\ \isavar{ent}\ \isavar{adm}\ \isavar{imp}\ {\isasymLongrightarrow}\ \isavar{ent}\ {\isacharparenleft}{\kern0pt}\isactrlbold v\isactrlsub {\isadigit{0}}\ \isactrlbold N\ {\isasymtriangleright}\ {\isasymupharpoonleft}{\isacharparenleft}{\kern0pt}\isactrlbold v\isactrlsub {\isadigit{0}}\ \isactrlbold N\ {\isasymtriangleright}\ {\isasymupharpoonleft}{\isacharparenleft}{\kern0pt}\isactrlbold v\isactrlsub {\isadigit{0}}\ \isactrlbold N\ {\isasymtriangleright}\ {\isasymupharpoonleft}\isavar{{\isasymGamma}}{\isacharparenright}{\kern0pt}{\isacharparenright}{\kern0pt}{\isacharparenright}{\kern0pt}\ {\isacharparenleft}{\kern0pt}\isactrlbold v\isactrlsub {\isadigit{0}}\ \isactrlbold N{\isacharparenright}{\kern0pt}\isasep\isanewline%
}%
\SNIP{Hybrids-Paper-Statements:thm:rim-ctx3-v+1-2}{%
\isaconst{rim{\isacharunderscore}{\kern0pt}host}\ \isavar{W}\ \isavar{HS}\ \isavar{ent}\ \isavar{adm}\ \isavar{imp}\ {\isasymLongrightarrow}\ \isavar{ent}\ {\isacharparenleft}{\kern0pt}\isactrlbold v\isactrlsub {\isadigit{0}}\ \isactrlbold N\ {\isasymtriangleright}\ {\isasymupharpoonleft}{\isacharparenleft}{\kern0pt}\isactrlbold v\isactrlsub {\isadigit{0}}\ \isactrlbold N\ {\isasymtriangleright}\ {\isasymupharpoonleft}{\isacharparenleft}{\kern0pt}\isactrlbold v\isactrlsub {\isadigit{0}}\ \isactrlbold N\ {\isasymtriangleright}\ {\isasymupharpoonleft}\isavar{{\isasymGamma}}{\isacharparenright}{\kern0pt}{\isacharparenright}{\kern0pt}{\isacharparenright}{\kern0pt}\ {\isacharparenleft}{\kern0pt}\isaconst{trmVar}\ {\isadigit{1}}\ \isactrlbold N{\isacharparenright}{\kern0pt}\isasep\isanewline%
}%
\SNIP{Hybrids-Paper-Statements:thm:rim-ctx3-v+1-3}{%
\isaconst{rim{\isacharunderscore}{\kern0pt}host}\ \isavar{W}\ \isavar{HS}\ \isavar{ent}\ \isavar{adm}\ \isavar{imp}\ {\isasymLongrightarrow}\ \isavar{ent}\ {\isacharparenleft}{\kern0pt}\isactrlbold v\isactrlsub {\isadigit{0}}\ \isactrlbold N\ {\isasymtriangleright}\ {\isasymupharpoonleft}{\isacharparenleft}{\kern0pt}\isactrlbold v\isactrlsub {\isadigit{0}}\ \isactrlbold N\ {\isasymtriangleright}\ {\isasymupharpoonleft}{\isacharparenleft}{\kern0pt}\isactrlbold v\isactrlsub {\isadigit{0}}\ \isactrlbold N\ {\isasymtriangleright}\ {\isasymupharpoonleft}\isavar{{\isasymGamma}}{\isacharparenright}{\kern0pt}{\isacharparenright}{\kern0pt}{\isacharparenright}{\kern0pt}\ {\isacharparenleft}{\kern0pt}\isaconst{trmVar}\ {\isadigit{2}}\ \isactrlbold N{\isacharparenright}{\kern0pt}}%
}%
\SNIP{Hybrids-Paper-Statements:thm:rim-fin0-E+1-0}{%
\isakeywordONE{thm}\isamarkupfalse%
\ rim{\isacharunderscore}{\kern0pt}fin{\isadigit{0}}{\isacharunderscore}{\kern0pt}E%
\isanewline%
}%
\SNIP{Hybrids-Paper-Statements:thm:rim-fin0-E+1-1}{%
\isa{{\isasymlbrakk}\isaconst{rim{\isacharunderscore}{\kern0pt}host}\ \isavar{W}\ \isavar{HS}\ \isavar{ent}\ \isavar{adm}\ \isavar{imp}{\isacharsemicolon}{\kern0pt}\ \isavar{ent}\ \isavar{{\isasymTheta}}\ {\isacharparenleft}{\kern0pt}\isaconst{rim{\isacharunderscore}{\kern0pt}per}\ \isavar{imp}\ {\isacharparenleft}{\kern0pt}\isaconst{gmsFin}\ {\isadigit{0}}{\isacharparenright}{\kern0pt}\ \isavar{{\isasymtau}}\ \isavar{{\isasymrho}}\ \isavar{z}\ \isavar{z{\isacharprime}{\kern0pt}}{\isacharparenright}{\kern0pt}{\isacharsemicolon}{\kern0pt}\ \isavar{ent}\ \isavar{{\isasymTheta}}\ {\isacharparenleft}{\kern0pt}\isavar{z}\ \isactrlbold N{\isacharparenright}{\kern0pt}{\isacharsemicolon}{\kern0pt}\ \isavar{ent}\ \isavar{{\isasymTheta}}\ {\isacharparenleft}{\kern0pt}\isavar{z{\isacharprime}{\kern0pt}}\ \isactrlbold N{\isacharparenright}{\kern0pt}{\isacharsemicolon}{\kern0pt}\ \isavar{W}\ \isavar{c}{\isasymrbrakk}\ {\isasymLongrightarrow}\ \isavar{ent}\ \isavar{{\isasymTheta}}\ \isavar{c}}%
}%
\SNIP{Hybrids-Paper-Statements:thm:rim-fin-cases+1-0}{%
\isakeywordONE{thm}\isamarkupfalse%
\ rim{\isacharunderscore}{\kern0pt}fin{\isacharunderscore}{\kern0pt}cases%
\isanewline%
}%
\SNIP{Hybrids-Paper-Statements:thm:rim-fin-cases+1-1}{%
\isa{{\isasymlbrakk}\isaconst{rim{\isacharunderscore}{\kern0pt}host}\ \isavar{W}\ \isavar{HS}\ \isavar{ent}\ \isavar{adm}\ \isavar{imp}{\isacharsemicolon}{\kern0pt}\ \isavar{ent}\ \isavar{{\isasymTheta}}\ {\isacharparenleft}{\kern0pt}\isavar{v}\ \isactrlbold N{\isacharparenright}{\kern0pt}{\isacharsemicolon}{\kern0pt}\ \isavar{ent}\ \isavar{{\isasymTheta}}\ {\isacharparenleft}{\kern0pt}\isaconst{rga{\isachardot}{\kern0pt}gapSub}\ {\isacharparenleft}{\kern0pt}\isactrlbold S\ \isavar{v}{\isacharparenright}{\kern0pt}\ {\isacharparenleft}{\kern0pt}\isactrlbold n\isavar{n}{\isacharparenright}{\kern0pt}\ \isactrlbold {\isacharequal}{\kern0pt}\ \isactrlbold {\isadigit{0}}{\isacharparenright}{\kern0pt}{\isacharsemicolon}{\kern0pt}\ \isavar{W}\ \isavar{c}{\isacharsemicolon}{\kern0pt}\ {\isasymAnd}\isabound{m}\ \isabound{{\isasymTheta}{\isacharprime}{\kern0pt}}{\isachardot}{\kern0pt}\ {\isasymlbrakk}\isabound{m}\ {\isacharless}{\kern0pt}\ \isavar{n}{\isacharsemicolon}{\kern0pt}\ {\isasymAnd}\isabound{{\isasymphi}}{\isachardot}{\kern0pt}\ \isavar{ent}\ \isavar{{\isasymTheta}}\ \isabound{{\isasymphi}}\ {\isasymLongrightarrow}\ \isavar{ent}\ \isabound{{\isasymTheta}{\isacharprime}{\kern0pt}}\ \isabound{{\isasymphi}}{\isacharsemicolon}{\kern0pt}\ \isavar{ent}\ \isabound{{\isasymTheta}{\isacharprime}{\kern0pt}}\ {\isacharparenleft}{\kern0pt}\isavar{v}\ \isactrlbold {\isacharequal}{\kern0pt}\ \isactrlbold n\isabound{m}{\isacharparenright}{\kern0pt}{\isasymrbrakk}\ {\isasymLongrightarrow}\ \isavar{ent}\ \isabound{{\isasymTheta}{\isacharprime}{\kern0pt}}\ \isavar{c}{\isasymrbrakk}\ {\isasymLongrightarrow}\ \isavar{ent}\ \isavar{{\isasymTheta}}\ \isavar{c}}%
}%
\SNIP{Hybrids-Paper-Statements:thm:rim-soundG+1-0}{%
\isakeywordONE{thm}\isamarkupfalse%
\ rim{\isacharunderscore}{\kern0pt}soundG%
\isanewline%
}%
\SNIP{Hybrids-Paper-Statements:thm:rim-soundG+1-1}{%
\isa{{\isasymlbrakk}\isaconst{rim{\isacharunderscore}{\kern0pt}host}\ \isavar{W}\ \isavar{HS}\ \isavar{ent}\ \isavar{adm}\ \isavar{imp}{\isacharsemicolon}{\kern0pt}\ {\isasymAnd}\isabound{A}{\isachardot}{\kern0pt}\ \isavar{jA}\ \isabound{A}\ {\isasymLongrightarrow}\ \isavar{adm}\ {\isacharparenleft}{\kern0pt}\isaconst{gms{\isacharunderscore}{\kern0pt}erT}\ \isabound{A}{\isacharparenright}{\kern0pt}{\isacharsemicolon}{\kern0pt}\ \isaconst{gml{\isacharunderscore}{\kern0pt}derGF}\ \isavar{jA}\ \isavar{n}\ \isavar{J}{\isacharsemicolon}{\kern0pt}\ \isaconst{gmk{\isacharunderscore}{\kern0pt}vctxGF}\ \isavar{jA}\ \isavar{n}\ {\isacharparenleft}{\kern0pt}\isaconst{gms{\isacharunderscore}{\kern0pt}gml{\isacharunderscore}{\kern0pt}ctx}\ \isavar{J}{\isacharparenright}{\kern0pt}{\isasymrbrakk}\ {\isasymLongrightarrow}\ \isaconst{rim{\isacharunderscore}{\kern0pt}host{\isachardot}{\kern0pt}rim{\isacharunderscore}{\kern0pt}holds}\ \isavar{ent}\ \isavar{adm}\ \isavar{imp}\ \isavar{J}}%
}%
\SNIP{Hybrids-Paper-Statements:thm:rim-lk-N+1-0}{%
\isakeywordONE{thm}\isamarkupfalse%
\ rim{\isacharunderscore}{\kern0pt}lk{\isacharunderscore}{\kern0pt}N%
\isanewline%
}%
\SNIP{Hybrids-Paper-Statements:thm:rim-lk-N+1-1}{%
\isa{{\isasymlbrakk}\isaconst{rim{\isacharunderscore}{\kern0pt}host}\ \isavar{W}\ \isavar{HS}\ \isavar{ent}\ \isavar{adm}\ \isavar{imp}{\isacharsemicolon}{\kern0pt}\ \isaconst{rim{\isacharunderscore}{\kern0pt}kit{\isachardot}{\kern0pt}rim{\isacharunderscore}{\kern0pt}envN}\ \isavar{ent}\ \isavar{{\isasymGamma}}\ \isavar{{\isasymrho}}{\isasymrbrakk}\ {\isasymLongrightarrow}\ \isavar{ent}\ \isavar{{\isasymGamma}}\ {\isacharparenleft}{\kern0pt}\isaconst{rga{\isachardot}{\kern0pt}cmLk}\ \isavar{{\isasymrho}}\ \isavar{i}\ \isactrlbold N{\isacharparenright}{\kern0pt}}%
}%
\SNIP{Hybrids-Paper-Statements:thm:rim-per-ZSuc+1-0}{%
\isakeywordONE{thm}\isamarkupfalse%
\ rim{\isacharunderscore}{\kern0pt}per{\isacharunderscore}{\kern0pt}ZSuc%
\isanewline%
}%
\SNIP{Hybrids-Paper-Statements:thm:rim-per-ZSuc+1-1}{%
\isa{\isaconst{rim{\isacharunderscore}{\kern0pt}host}\ \isavar{W}\ \isavar{HS}\ \isavar{ent}\ \isavar{adm}\ \isavar{imp}\ {\isasymLongrightarrow}\ \isaconst{rim{\isacharunderscore}{\kern0pt}per}\ \isavar{imp}\ {\isacharparenleft}{\kern0pt}\isaconst{gms{\isacharunderscore}{\kern0pt}subT}\ {\isacharparenleft}{\kern0pt}\isaconst{case{\isacharunderscore}{\kern0pt}nat}\ {\isacharparenleft}{\kern0pt}\isaconst{gmsSuc}\ {\isacharparenleft}{\kern0pt}\isaconst{gmsV}\ {\isacharparenleft}{\kern0pt}\isaconst{Suc}\ {\isadigit{0}}{\isacharparenright}{\kern0pt}{\isacharparenright}{\kern0pt}{\isacharparenright}{\kern0pt}\ {\isacharparenleft}{\kern0pt}{\isasymlambda}\isabound{i}{\isachardot}{\kern0pt}\ \isaconst{gmsV}\ {\isacharparenleft}{\kern0pt}\isaconst{Suc}\ {\isacharparenleft}{\kern0pt}\isaconst{Suc}\ \isabound{i}{\isacharparenright}{\kern0pt}{\isacharparenright}{\kern0pt}{\isacharparenright}{\kern0pt}{\isacharparenright}{\kern0pt}\ \isavar{Zm}{\isacharparenright}{\kern0pt}\ {\isacharparenleft}{\kern0pt}\isaconst{gms{\isacharunderscore}{\kern0pt}upS}\ {\isacharparenleft}{\kern0pt}\isaconst{gms{\isacharunderscore}{\kern0pt}upS}\ \isavar{{\isasymtau}}{\isacharparenright}{\kern0pt}{\isacharparenright}{\kern0pt}\ \isavar{{\isasymrho}{\isadigit{2}}{\isachardot}{\kern0pt}{\isadigit{0}}}\ \isavar{u}\ \isavar{v}\ {\isacharequal}{\kern0pt}\ \isaconst{rim{\isacharunderscore}{\kern0pt}per}\ \isavar{imp}\ \isavar{Zm}\ {\isacharparenleft}{\kern0pt}\isaconst{case{\isacharunderscore}{\kern0pt}nat}\ {\isacharparenleft}{\kern0pt}\isaconst{gmsSuc}\ {\isacharparenleft}{\kern0pt}\isaconst{gmsV}\ {\isacharparenleft}{\kern0pt}\isaconst{Suc}\ {\isadigit{0}}{\isacharparenright}{\kern0pt}{\isacharparenright}{\kern0pt}{\isacharparenright}{\kern0pt}\ {\isacharparenleft}{\kern0pt}{\isasymlambda}\isabound{i}{\isachardot}{\kern0pt}\ \isaconst{gms{\isacharunderscore}{\kern0pt}liftO}\ {\isacharparenleft}{\kern0pt}\isaconst{gms{\isacharunderscore}{\kern0pt}liftO}\ {\isacharparenleft}{\kern0pt}\isavar{{\isasymtau}}\ \isabound{i}{\isacharparenright}{\kern0pt}{\isacharparenright}{\kern0pt}{\isacharparenright}{\kern0pt}{\isacharparenright}{\kern0pt}\ \isavar{{\isasymrho}{\isadigit{2}}{\isachardot}{\kern0pt}{\isadigit{0}}}\ \isavar{u}\ \isavar{v}}%
}%
\SNIP{Hybrids-Paper-Statements:thm:rim-per-inst+1-0}{%
\isakeywordONE{thm}\isamarkupfalse%
\ rim{\isacharunderscore}{\kern0pt}per{\isacharunderscore}{\kern0pt}inst%
\isanewline%
}%
\SNIP{Hybrids-Paper-Statements:thm:rim-per-inst+1-1}{%
\isa{\isaconst{rim{\isacharunderscore}{\kern0pt}host}\ \isavar{W}\ \isavar{HS}\ \isavar{ent}\ \isavar{adm}\ \isavar{imp}\ {\isasymLongrightarrow}\ \isaconst{rim{\isacharunderscore}{\kern0pt}per}\ \isavar{imp}\ {\isacharparenleft}{\kern0pt}\isaconst{gms{\isacharunderscore}{\kern0pt}subT}\ {\isacharparenleft}{\kern0pt}\isaconst{case{\isacharunderscore}{\kern0pt}nat}\ \isavar{x}\ \isaconst{gmsV}{\isacharparenright}{\kern0pt}\ \isavar{Y}{\isacharparenright}{\kern0pt}\ \isavar{{\isasymtau}}\ \isavar{{\isasymrho}}\ \isavar{z}\ \isavar{z{\isacharprime}{\kern0pt}}\ {\isacharequal}{\kern0pt}\ \isaconst{rim{\isacharunderscore}{\kern0pt}per}\ \isavar{imp}\ \isavar{Y}\ {\isacharparenleft}{\kern0pt}\isaconst{case{\isacharunderscore}{\kern0pt}nat}\ {\isacharparenleft}{\kern0pt}\isaconst{gms{\isacharunderscore}{\kern0pt}subO}\ \isavar{{\isasymtau}}\ \isavar{x}{\isacharparenright}{\kern0pt}\ \isavar{{\isasymtau}}{\isacharparenright}{\kern0pt}\ \isavar{{\isasymrho}}\ \isavar{z}\ \isavar{z{\isacharprime}{\kern0pt}}}%
}%
\SNIP{Hybrids-Paper-Statements:thm:rim-piF-sy+1-0}{%
\isakeywordONE{thm}\isamarkupfalse%
\ rim{\isacharunderscore}{\kern0pt}piF{\isacharunderscore}{\kern0pt}sy%
\isanewline%
}%
\SNIP{Hybrids-Paper-Statements:thm:rim-piF-sy+1-1}{%
\isa{{\isasymlbrakk}\isaconst{rim{\isacharunderscore}{\kern0pt}host}\ \isavar{W}\ \isavar{HS}\ \isavar{ent}\ \isavar{adm}\ \isavar{imp}{\isacharsemicolon}{\kern0pt}\ \isaconst{rim{\isacharunderscore}{\kern0pt}host{\isachardot}{\kern0pt}rim{\isacharunderscore}{\kern0pt}KC}\ \isavar{ent}\ \isavar{adm}\ \isavar{imp}\ \isavar{{\isasymDelta}}{\isacharsemicolon}{\kern0pt}\ \isaconst{rim{\isacharunderscore}{\kern0pt}host{\isachardot}{\kern0pt}rim{\isacharunderscore}{\kern0pt}KTb}\ \isavar{ent}\ \isavar{imp}\ \isavar{{\isasymDelta}}\ \isavar{X}{\isacharsemicolon}{\kern0pt}\ \isaconst{rim{\isacharunderscore}{\kern0pt}host{\isachardot}{\kern0pt}rim{\isacharunderscore}{\kern0pt}KTb}\ \isavar{ent}\ \isavar{imp}\ {\isacharparenleft}{\kern0pt}\isavar{X}\ {\isacharhash}{\kern0pt}\ \isavar{{\isasymDelta}}{\isacharparenright}{\kern0pt}\ \isavar{Y}{\isacharsemicolon}{\kern0pt}\ \isavar{adm}\ \isavar{X}{\isacharsemicolon}{\kern0pt}\ \isaconst{rim{\isacharunderscore}{\kern0pt}host{\isachardot}{\kern0pt}rim{\isacharunderscore}{\kern0pt}Rel}\ \isavar{ent}\ \isavar{imp}\ \isavar{{\isasymTheta}}\ \isavar{{\isasymDelta}}\ \isavar{{\isasymtau}}\ \isavar{{\isasymrho}}\ \isavar{{\isasymtau}}\ \isavar{{\isasymrho}}{\isacharsemicolon}{\kern0pt}\ \isavar{ent}\ \isavar{{\isasymTheta}}\ {\isacharparenleft}{\kern0pt}\isavar{z}\ \isactrlbold N{\isacharparenright}{\kern0pt}{\isacharsemicolon}{\kern0pt}\ \isavar{ent}\ \isavar{{\isasymTheta}}\ {\isacharparenleft}{\kern0pt}\isavar{z{\isacharprime}{\kern0pt}}\ \isactrlbold N{\isacharparenright}{\kern0pt}{\isacharsemicolon}{\kern0pt}\ \isavar{ent}\ \isavar{{\isasymTheta}}\ {\isacharparenleft}{\kern0pt}\isaconst{rim{\isacharunderscore}{\kern0pt}per}\ \isavar{imp}\ {\isacharparenleft}{\kern0pt}\isaconst{gmsPi}\ \isavar{X}\ \isavar{Y}{\isacharparenright}{\kern0pt}\ \isavar{{\isasymtau}}\ \isavar{{\isasymrho}}\ \isavar{z}\ \isavar{z{\isacharprime}{\kern0pt}}{\isacharparenright}{\kern0pt}{\isasymrbrakk}\ {\isasymLongrightarrow}\ \isavar{ent}\ \isavar{{\isasymTheta}}\ {\isacharparenleft}{\kern0pt}\isaconst{rim{\isacharunderscore}{\kern0pt}per}\ \isavar{imp}\ {\isacharparenleft}{\kern0pt}\isaconst{gmsPi}\ \isavar{X}\ \isavar{Y}{\isacharparenright}{\kern0pt}\ \isavar{{\isasymtau}}\ \isavar{{\isasymrho}}\ \isavar{z{\isacharprime}{\kern0pt}}\ \isavar{z}{\isacharparenright}{\kern0pt}}%
}%
\SNIP{Hybrids-Paper-Statements:thm:rim-piF-tr+1-0}{%
\isakeywordONE{thm}\isamarkupfalse%
\ rim{\isacharunderscore}{\kern0pt}piF{\isacharunderscore}{\kern0pt}tr%
\isanewline%
}%
\SNIP{Hybrids-Paper-Statements:thm:rim-piF-tr+1-1}{%
\isa{{\isasymlbrakk}\isaconst{rim{\isacharunderscore}{\kern0pt}host}\ \isavar{W}\ \isavar{HS}\ \isavar{ent}\ \isavar{adm}\ \isavar{imp}{\isacharsemicolon}{\kern0pt}\ \isaconst{rim{\isacharunderscore}{\kern0pt}host{\isachardot}{\kern0pt}rim{\isacharunderscore}{\kern0pt}KC}\ \isavar{ent}\ \isavar{adm}\ \isavar{imp}\ \isavar{{\isasymDelta}}{\isacharsemicolon}{\kern0pt}\ \isaconst{rim{\isacharunderscore}{\kern0pt}host{\isachardot}{\kern0pt}rim{\isacharunderscore}{\kern0pt}KTb}\ \isavar{ent}\ \isavar{imp}\ \isavar{{\isasymDelta}}\ \isavar{X}{\isacharsemicolon}{\kern0pt}\ \isaconst{rim{\isacharunderscore}{\kern0pt}host{\isachardot}{\kern0pt}rim{\isacharunderscore}{\kern0pt}KTb}\ \isavar{ent}\ \isavar{imp}\ {\isacharparenleft}{\kern0pt}\isavar{X}\ {\isacharhash}{\kern0pt}\ \isavar{{\isasymDelta}}{\isacharparenright}{\kern0pt}\ \isavar{Y}{\isacharsemicolon}{\kern0pt}\ \isavar{adm}\ \isavar{X}{\isacharsemicolon}{\kern0pt}\ \isaconst{rim{\isacharunderscore}{\kern0pt}host{\isachardot}{\kern0pt}rim{\isacharunderscore}{\kern0pt}Rel}\ \isavar{ent}\ \isavar{imp}\ \isavar{{\isasymTheta}}\ \isavar{{\isasymDelta}}\ \isavar{{\isasymtau}}\ \isavar{{\isasymrho}}\ \isavar{{\isasymtau}{\isacharprime}{\kern0pt}}\ \isavar{{\isasymrho}{\isacharprime}{\kern0pt}}{\isacharsemicolon}{\kern0pt}\ \isavar{ent}\ \isavar{{\isasymTheta}}\ {\isacharparenleft}{\kern0pt}\isavar{z}\ \isactrlbold N{\isacharparenright}{\kern0pt}{\isacharsemicolon}{\kern0pt}\ \isavar{ent}\ \isavar{{\isasymTheta}}\ {\isacharparenleft}{\kern0pt}\isavar{z{\isacharprime}{\kern0pt}}\ \isactrlbold N{\isacharparenright}{\kern0pt}{\isacharsemicolon}{\kern0pt}\ \isavar{ent}\ \isavar{{\isasymTheta}}\ {\isacharparenleft}{\kern0pt}\isaconst{rim{\isacharunderscore}{\kern0pt}per}\ \isavar{imp}\ {\isacharparenleft}{\kern0pt}\isaconst{gmsPi}\ \isavar{X}\ \isavar{Y}{\isacharparenright}{\kern0pt}\ \isavar{{\isasymtau}}\ \isavar{{\isasymrho}}\ \isavar{z}\ \isavar{z{\isacharprime}{\kern0pt}}{\isacharparenright}{\kern0pt}{\isasymrbrakk}\ {\isasymLongrightarrow}\ \isavar{ent}\ \isavar{{\isasymTheta}}\ {\isacharparenleft}{\kern0pt}\isaconst{rim{\isacharunderscore}{\kern0pt}per}\ \isavar{imp}\ {\isacharparenleft}{\kern0pt}\isaconst{gmsPi}\ \isavar{X}\ \isavar{Y}{\isacharparenright}{\kern0pt}\ \isavar{{\isasymtau}{\isacharprime}{\kern0pt}}\ \isavar{{\isasymrho}{\isacharprime}{\kern0pt}}\ \isavar{z}\ \isavar{z{\isacharprime}{\kern0pt}}{\isacharparenright}{\kern0pt}}%
}%
\SNIP{Hybrids-Paper-Statements:thm:rim-piF-tt+1-0}{%
\isakeywordONE{thm}\isamarkupfalse%
\ rim{\isacharunderscore}{\kern0pt}piF{\isacharunderscore}{\kern0pt}tt%
\isanewline%
}%
\SNIP{Hybrids-Paper-Statements:thm:rim-piF-tt+1-1}{%
\isa{{\isasymlbrakk}\isaconst{rim{\isacharunderscore}{\kern0pt}host}\ \isavar{W}\ \isavar{HS}\ \isavar{ent}\ \isavar{adm}\ \isavar{imp}{\isacharsemicolon}{\kern0pt}\ \isaconst{rim{\isacharunderscore}{\kern0pt}host{\isachardot}{\kern0pt}rim{\isacharunderscore}{\kern0pt}KC}\ \isavar{ent}\ \isavar{adm}\ \isavar{imp}\ \isavar{{\isasymDelta}}{\isacharsemicolon}{\kern0pt}\ \isaconst{rim{\isacharunderscore}{\kern0pt}host{\isachardot}{\kern0pt}rim{\isacharunderscore}{\kern0pt}KTb}\ \isavar{ent}\ \isavar{imp}\ \isavar{{\isasymDelta}}\ \isavar{X}{\isacharsemicolon}{\kern0pt}\ \isaconst{rim{\isacharunderscore}{\kern0pt}host{\isachardot}{\kern0pt}rim{\isacharunderscore}{\kern0pt}KTb}\ \isavar{ent}\ \isavar{imp}\ {\isacharparenleft}{\kern0pt}\isavar{X}\ {\isacharhash}{\kern0pt}\ \isavar{{\isasymDelta}}{\isacharparenright}{\kern0pt}\ \isavar{Y}{\isacharsemicolon}{\kern0pt}\ \isavar{adm}\ \isavar{X}{\isacharsemicolon}{\kern0pt}\ \isaconst{rim{\isacharunderscore}{\kern0pt}host{\isachardot}{\kern0pt}rim{\isacharunderscore}{\kern0pt}Rel}\ \isavar{ent}\ \isavar{imp}\ \isavar{{\isasymTheta}}\ \isavar{{\isasymDelta}}\ \isavar{{\isasymtau}}\ \isavar{{\isasymrho}}\ \isavar{{\isasymtau}}\ \isavar{{\isasymrho}}{\isacharsemicolon}{\kern0pt}\ \isavar{ent}\ \isavar{{\isasymTheta}}\ {\isacharparenleft}{\kern0pt}\isavar{z}\ \isactrlbold N{\isacharparenright}{\kern0pt}{\isacharsemicolon}{\kern0pt}\ \isavar{ent}\ \isavar{{\isasymTheta}}\ {\isacharparenleft}{\kern0pt}\isavar{z{\isacharprime}{\kern0pt}}\ \isactrlbold N{\isacharparenright}{\kern0pt}{\isacharsemicolon}{\kern0pt}\ \isavar{ent}\ \isavar{{\isasymTheta}}\ {\isacharparenleft}{\kern0pt}\isavar{z{\isacharprime}{\kern0pt}{\isacharprime}{\kern0pt}}\ \isactrlbold N{\isacharparenright}{\kern0pt}{\isacharsemicolon}{\kern0pt}\ \isavar{ent}\ \isavar{{\isasymTheta}}\ {\isacharparenleft}{\kern0pt}\isaconst{rim{\isacharunderscore}{\kern0pt}per}\ \isavar{imp}\ {\isacharparenleft}{\kern0pt}\isaconst{gmsPi}\ \isavar{X}\ \isavar{Y}{\isacharparenright}{\kern0pt}\ \isavar{{\isasymtau}}\ \isavar{{\isasymrho}}\ \isavar{z}\ \isavar{z{\isacharprime}{\kern0pt}}{\isacharparenright}{\kern0pt}{\isacharsemicolon}{\kern0pt}\ \isavar{ent}\ \isavar{{\isasymTheta}}\ {\isacharparenleft}{\kern0pt}\isaconst{rim{\isacharunderscore}{\kern0pt}per}\ \isavar{imp}\ {\isacharparenleft}{\kern0pt}\isaconst{gmsPi}\ \isavar{X}\ \isavar{Y}{\isacharparenright}{\kern0pt}\ \isavar{{\isasymtau}}\ \isavar{{\isasymrho}}\ \isavar{z{\isacharprime}{\kern0pt}}\ \isavar{z{\isacharprime}{\kern0pt}{\isacharprime}{\kern0pt}}{\isacharparenright}{\kern0pt}{\isasymrbrakk}\ {\isasymLongrightarrow}\ \isavar{ent}\ \isavar{{\isasymTheta}}\ {\isacharparenleft}{\kern0pt}\isaconst{rim{\isacharunderscore}{\kern0pt}per}\ \isavar{imp}\ {\isacharparenleft}{\kern0pt}\isaconst{gmsPi}\ \isavar{X}\ \isavar{Y}{\isacharparenright}{\kern0pt}\ \isavar{{\isasymtau}}\ \isavar{{\isasymrho}}\ \isavar{z}\ \isavar{z{\isacharprime}{\kern0pt}{\isacharprime}{\kern0pt}}{\isacharparenright}{\kern0pt}}%
}%
\SNIP{Hybrids-Paper-Statements:thm:rim-pi-E+1-0}{%
\isakeywordONE{thm}\isamarkupfalse%
\ rim{\isacharunderscore}{\kern0pt}pi{\isacharunderscore}{\kern0pt}E%
\isanewline%
}%
\SNIP{Hybrids-Paper-Statements:thm:rim-pi-E+1-1}{%
\isa{{\isasymlbrakk}\isaconst{rim{\isacharunderscore}{\kern0pt}host}\ \isavar{W}\ \isavar{HS}\ \isavar{ent}\ \isavar{adm}\ \isavar{imp}{\isacharsemicolon}{\kern0pt}\ \isavar{ent}\ \isavar{{\isasymTheta}}\ {\isacharparenleft}{\kern0pt}\isaconst{rim{\isacharunderscore}{\kern0pt}per}\ \isavar{imp}\ {\isacharparenleft}{\kern0pt}\isaconst{gmsPi}\ \isavar{A}\ \isavar{B}{\isacharparenright}{\kern0pt}\ \isavar{{\isasymtau}}\ \isavar{{\isasymrho}}\ \isavar{z}\ \isavar{z{\isacharprime}{\kern0pt}}{\isacharparenright}{\kern0pt}{\isacharsemicolon}{\kern0pt}\ \isavar{ent}\ \isavar{{\isasymTheta}}\ {\isacharparenleft}{\kern0pt}\isaconst{rim{\isacharunderscore}{\kern0pt}per}\ \isavar{imp}\ \isavar{A}\ \isavar{{\isasymtau}}\ \isavar{{\isasymrho}}\ \isavar{x}\ \isavar{x{\isacharprime}{\kern0pt}}{\isacharparenright}{\kern0pt}{\isacharsemicolon}{\kern0pt}\ \isaconst{rim{\isacharunderscore}{\kern0pt}kit{\isachardot}{\kern0pt}rim{\isacharunderscore}{\kern0pt}envN}\ \isavar{ent}\ \isavar{{\isasymTheta}}\ \isavar{{\isasymrho}}{\isacharsemicolon}{\kern0pt}\ \isavar{ent}\ \isavar{{\isasymTheta}}\ {\isacharparenleft}{\kern0pt}\isavar{x}\ \isactrlbold N{\isacharparenright}{\kern0pt}{\isacharsemicolon}{\kern0pt}\ \isavar{ent}\ \isavar{{\isasymTheta}}\ {\isacharparenleft}{\kern0pt}\isavar{x{\isacharprime}{\kern0pt}}\ \isactrlbold N{\isacharparenright}{\kern0pt}{\isacharsemicolon}{\kern0pt}\ \isavar{ent}\ \isavar{{\isasymTheta}}\ {\isacharparenleft}{\kern0pt}\isavar{z}\ \isactrlbold N{\isacharparenright}{\kern0pt}{\isacharsemicolon}{\kern0pt}\ \isavar{ent}\ \isavar{{\isasymTheta}}\ {\isacharparenleft}{\kern0pt}\isavar{z{\isacharprime}{\kern0pt}}\ \isactrlbold N{\isacharparenright}{\kern0pt}{\isasymrbrakk}\ {\isasymLongrightarrow}\ \isavar{ent}\ \isavar{{\isasymTheta}}\ {\isacharparenleft}{\kern0pt}\isaconst{rim{\isacharunderscore}{\kern0pt}per}\ \isavar{imp}\ \isavar{B}\ {\isacharparenleft}{\kern0pt}\isaconst{gms{\isacharunderscore}{\kern0pt}upS}\ \isavar{{\isasymtau}}{\isacharparenright}{\kern0pt}\ {\isacharparenleft}{\kern0pt}\isavar{x}\ {\isacharhash}{\kern0pt}\ \isavar{{\isasymrho}}{\isacharparenright}{\kern0pt}\ {\isacharparenleft}{\kern0pt}\isaconst{rga{\isachardot}{\kern0pt}cmApp}\ \isavar{z}\ \isavar{x}{\isacharparenright}{\kern0pt}\ {\isacharparenleft}{\kern0pt}\isaconst{rga{\isachardot}{\kern0pt}cmApp}\ \isavar{z{\isacharprime}{\kern0pt}}\ \isavar{x{\isacharprime}{\kern0pt}}{\isacharparenright}{\kern0pt}{\isacharparenright}{\kern0pt}}%
}%
\SNIP{Hybrids-Paper-Statements:thm:rim-pi-I+1-0}{%
\isakeywordONE{thm}\isamarkupfalse%
\ rim{\isacharunderscore}{\kern0pt}pi{\isacharunderscore}{\kern0pt}I%
\isanewline%
}%
\SNIP{Hybrids-Paper-Statements:thm:rim-pi-I+1-1}{%
\isa{{\isasymlbrakk}\isaconst{rim{\isacharunderscore}{\kern0pt}host}\ \isavar{W}\ \isavar{HS}\ \isavar{ent}\ \isavar{adm}\ \isavar{imp}{\isacharsemicolon}{\kern0pt}\ \isavar{adm}\ \isavar{A}{\isacharsemicolon}{\kern0pt}\ \isaconst{rim{\isacharunderscore}{\kern0pt}kit{\isachardot}{\kern0pt}rim{\isacharunderscore}{\kern0pt}envN}\ \isavar{ent}\ \isavar{{\isasymTheta}}\ \isavar{{\isasymrho}}{\isacharsemicolon}{\kern0pt}\ \isavar{ent}\ {\isacharparenleft}{\kern0pt}\isaconst{rim{\isacharunderscore}{\kern0pt}hyp}\ \isavar{imp}\ \isavar{A}\ \isavar{{\isasymtau}}\ {\isacharparenleft}{\kern0pt}\isaconst{map}\ {\isacharparenleft}{\kern0pt}\isaconst{lift}\ {\isadigit{0}}\ {\isadigit{3}}{\isacharparenright}{\kern0pt}\ \isavar{{\isasymrho}}{\isacharparenright}{\kern0pt}\ {\isacharparenleft}{\kern0pt}\isaconst{trmVar}\ {\isadigit{2}}{\isacharparenright}{\kern0pt}\ {\isacharparenleft}{\kern0pt}\isaconst{trmVar}\ {\isadigit{1}}{\isacharparenright}{\kern0pt}\ \isactrlbold v\isactrlsub {\isadigit{0}}\ {\isasymtriangleright}\ \isactrlbold v\isactrlsub {\isadigit{0}}\ \isactrlbold N\ {\isasymtriangleright}\ {\isasymupharpoonleft}{\isacharparenleft}{\kern0pt}\isactrlbold v\isactrlsub {\isadigit{0}}\ \isactrlbold N\ {\isasymtriangleright}\ {\isasymupharpoonleft}{\isacharparenleft}{\kern0pt}\isactrlbold v\isactrlsub {\isadigit{0}}\ \isactrlbold N\ {\isasymtriangleright}\ {\isasymupharpoonleft}\isavar{{\isasymTheta}}{\isacharparenright}{\kern0pt}{\isacharparenright}{\kern0pt}{\isacharparenright}{\kern0pt}\ {\isacharparenleft}{\kern0pt}\isaconst{rim{\isacharunderscore}{\kern0pt}per}\ \isavar{imp}\ \isavar{B}\ {\isacharparenleft}{\kern0pt}\isaconst{gms{\isacharunderscore}{\kern0pt}upS}\ \isavar{{\isasymtau}}{\isacharparenright}{\kern0pt}\ {\isacharparenleft}{\kern0pt}\isaconst{trmVar}\ {\isadigit{2}}\ {\isacharhash}{\kern0pt}\ \isaconst{map}\ {\isacharparenleft}{\kern0pt}\isaconst{lift}\ {\isadigit{0}}\ {\isadigit{3}}{\isacharparenright}{\kern0pt}\ \isavar{{\isasymrho}}{\isacharparenright}{\kern0pt}\ {\isacharparenleft}{\kern0pt}\isaconst{rga{\isachardot}{\kern0pt}cmApp}\ {\isacharparenleft}{\kern0pt}\isaconst{lift}\ {\isadigit{0}}\ {\isadigit{3}}\ \isavar{z}{\isacharparenright}{\kern0pt}\ {\isacharparenleft}{\kern0pt}\isaconst{trmVar}\ {\isadigit{2}}{\isacharparenright}{\kern0pt}{\isacharparenright}{\kern0pt}\ {\isacharparenleft}{\kern0pt}\isaconst{rga{\isachardot}{\kern0pt}cmApp}\ {\isacharparenleft}{\kern0pt}\isaconst{lift}\ {\isadigit{0}}\ {\isadigit{3}}\ \isavar{z{\isacharprime}{\kern0pt}}{\isacharparenright}{\kern0pt}\ {\isacharparenleft}{\kern0pt}\isaconst{trmVar}\ {\isadigit{1}}{\isacharparenright}{\kern0pt}{\isacharparenright}{\kern0pt}{\isacharparenright}{\kern0pt}{\isasymrbrakk}\ {\isasymLongrightarrow}\ \isavar{ent}\ \isavar{{\isasymTheta}}\ {\isacharparenleft}{\kern0pt}\isaconst{rim{\isacharunderscore}{\kern0pt}per}\ \isavar{imp}\ {\isacharparenleft}{\kern0pt}\isaconst{gmsPi}\ \isavar{A}\ \isavar{B}{\isacharparenright}{\kern0pt}\ \isavar{{\isasymtau}}\ \isavar{{\isasymrho}}\ \isavar{z}\ \isavar{z{\isacharprime}{\kern0pt}}{\isacharparenright}{\kern0pt}}%
}%
\SNIP{Hybrids-Paper-Statements:thm:rim-pi-app+1-0}{%
\isakeywordONE{thm}\isamarkupfalse%
\ rim{\isacharunderscore}{\kern0pt}pi{\isacharunderscore}{\kern0pt}app%
\isanewline%
}%
\SNIP{Hybrids-Paper-Statements:thm:rim-pi-app+1-1}{%
\isa{{\isasymlbrakk}\isaconst{rim{\isacharunderscore}{\kern0pt}host}\ \isavar{W}\ \isavar{HS}\ \isavar{ent}\ \isavar{adm}\ \isavar{imp}{\isacharsemicolon}{\kern0pt}\ \isavar{ent}\ \isavar{{\isasymTheta}}\ {\isacharparenleft}{\kern0pt}\isaconst{rim{\isacharunderscore}{\kern0pt}per}\ \isavar{imp}\ {\isacharparenleft}{\kern0pt}\isaconst{gmsPi}\ \isavar{A}\ \isavar{B}{\isacharparenright}{\kern0pt}\ \isavar{{\isasymtau}}\ \isavar{{\isasymrho}}\ \isavar{z}\ \isavar{z{\isacharprime}{\kern0pt}}{\isacharparenright}{\kern0pt}{\isacharsemicolon}{\kern0pt}\ \isavar{ent}\ \isavar{{\isasymTheta}}\ {\isacharparenleft}{\kern0pt}\isaconst{rim{\isacharunderscore}{\kern0pt}hyp}\ \isavar{imp}\ \isavar{A}\ \isavar{{\isasymtau}}\ \isavar{{\isasymrho}}\ \isavar{x}\ \isavar{x{\isacharprime}{\kern0pt}}\ \isavar{w}{\isacharparenright}{\kern0pt}{\isacharsemicolon}{\kern0pt}\ \isaconst{rim{\isacharunderscore}{\kern0pt}kit{\isachardot}{\kern0pt}rim{\isacharunderscore}{\kern0pt}envN}\ \isavar{ent}\ \isavar{{\isasymTheta}}\ \isavar{{\isasymrho}}{\isacharsemicolon}{\kern0pt}\ \isavar{ent}\ \isavar{{\isasymTheta}}\ {\isacharparenleft}{\kern0pt}\isavar{x}\ \isactrlbold N{\isacharparenright}{\kern0pt}{\isacharsemicolon}{\kern0pt}\ \isavar{ent}\ \isavar{{\isasymTheta}}\ {\isacharparenleft}{\kern0pt}\isavar{x{\isacharprime}{\kern0pt}}\ \isactrlbold N{\isacharparenright}{\kern0pt}{\isacharsemicolon}{\kern0pt}\ \isavar{ent}\ \isavar{{\isasymTheta}}\ {\isacharparenleft}{\kern0pt}\isavar{w}\ \isactrlbold N{\isacharparenright}{\kern0pt}{\isacharsemicolon}{\kern0pt}\ \isavar{ent}\ \isavar{{\isasymTheta}}\ {\isacharparenleft}{\kern0pt}\isavar{z}\ \isactrlbold N{\isacharparenright}{\kern0pt}{\isacharsemicolon}{\kern0pt}\ \isavar{ent}\ \isavar{{\isasymTheta}}\ {\isacharparenleft}{\kern0pt}\isavar{z{\isacharprime}{\kern0pt}}\ \isactrlbold N{\isacharparenright}{\kern0pt}{\isasymrbrakk}\ {\isasymLongrightarrow}\ \isavar{ent}\ \isavar{{\isasymTheta}}\ {\isacharparenleft}{\kern0pt}\isaconst{rim{\isacharunderscore}{\kern0pt}per}\ \isavar{imp}\ \isavar{B}\ {\isacharparenleft}{\kern0pt}\isaconst{gms{\isacharunderscore}{\kern0pt}upS}\ \isavar{{\isasymtau}}{\isacharparenright}{\kern0pt}\ {\isacharparenleft}{\kern0pt}\isavar{x}\ {\isacharhash}{\kern0pt}\ \isavar{{\isasymrho}}{\isacharparenright}{\kern0pt}\ {\isacharparenleft}{\kern0pt}\isaconst{rga{\isachardot}{\kern0pt}cmApp}\ \isavar{z}\ \isavar{x}{\isacharparenright}{\kern0pt}\ {\isacharparenleft}{\kern0pt}\isaconst{rga{\isachardot}{\kern0pt}cmApp}\ \isavar{z{\isacharprime}{\kern0pt}}\ \isavar{x{\isacharprime}{\kern0pt}}{\isacharparenright}{\kern0pt}{\isacharparenright}{\kern0pt}}%
}%
\SNIP{Hybrids-Paper-Statements:thm:rim-pi-inst+1-0}{%
\isakeywordONE{thm}\isamarkupfalse%
\ rim{\isacharunderscore}{\kern0pt}pi{\isacharunderscore}{\kern0pt}inst%
\isanewline%
}%
\SNIP{Hybrids-Paper-Statements:thm:rim-pi-inst+1-1}{%
\isa{{\isasymlbrakk}\isaconst{rim{\isacharunderscore}{\kern0pt}host}\ \isavar{W}\ \isavar{HS}\ \isavar{ent}\ \isavar{adm}\ \isavar{imp}{\isacharsemicolon}{\kern0pt}\ \isavar{ent}\ \isavar{{\isasymTheta}}\ {\isacharparenleft}{\kern0pt}\isaconst{rim{\isacharunderscore}{\kern0pt}per}\ \isavar{imp}\ {\isacharparenleft}{\kern0pt}\isaconst{gmsPi}\ \isavar{A}\ \isavar{B}{\isacharparenright}{\kern0pt}\ \isavar{{\isasymtau}}\ \isavar{{\isasymrho}}\ \isavar{z}\ \isavar{z{\isacharprime}{\kern0pt}}{\isacharparenright}{\kern0pt}{\isacharsemicolon}{\kern0pt}\ \isavar{ent}\ \isavar{{\isasymTheta}}\ {\isacharparenleft}{\kern0pt}\isavar{x}\ \isactrlbold N{\isacharparenright}{\kern0pt}{\isacharsemicolon}{\kern0pt}\ \isavar{ent}\ \isavar{{\isasymTheta}}\ {\isacharparenleft}{\kern0pt}\isavar{x{\isacharprime}{\kern0pt}}\ \isactrlbold N{\isacharparenright}{\kern0pt}{\isacharsemicolon}{\kern0pt}\ \isavar{ent}\ \isavar{{\isasymTheta}}\ {\isacharparenleft}{\kern0pt}\isavar{w}\ \isactrlbold N{\isacharparenright}{\kern0pt}{\isasymrbrakk}\ {\isasymLongrightarrow}\ \isavar{ent}\ \isavar{{\isasymTheta}}\ {\isacharparenleft}{\kern0pt}\isaconst{rim{\isacharunderscore}{\kern0pt}piB}\ \isavar{imp}\ \isavar{A}\ \isavar{B}\ \isavar{{\isasymtau}}\ \isavar{{\isasymrho}}\ \isavar{z}\ \isavar{z{\isacharprime}{\kern0pt}}\ \isavar{x}\ \isavar{x{\isacharprime}{\kern0pt}}\ \isavar{w}{\isacharparenright}{\kern0pt}}%
}%
\SNIP{Hybrids-Paper-Statements:thm:rim-plus-cases+1-0}{%
\isakeywordONE{thm}\isamarkupfalse%
\ rim{\isacharunderscore}{\kern0pt}plus{\isacharunderscore}{\kern0pt}cases%
\isanewline%
}%
\SNIP{Hybrids-Paper-Statements:thm:rim-plus-cases+1-1}{%
\isa{{\isasymlbrakk}\isaconst{rim{\isacharunderscore}{\kern0pt}host}\ \isavar{W}\ \isavar{HS}\ \isavar{ent}\ \isavar{adm}\ \isavar{imp}{\isacharsemicolon}{\kern0pt}\ \isavar{ent}\ \isavar{{\isasymTheta}}\ {\isacharparenleft}{\kern0pt}\isaconst{rim{\isacharunderscore}{\kern0pt}per}\ \isavar{imp}\ {\isacharparenleft}{\kern0pt}\isaconst{gmsPlus}\ \isavar{A}\ \isavar{B}{\isacharparenright}{\kern0pt}\ \isavar{{\isasymtau}}\ \isavar{{\isasymrho}}\ \isavar{z}\ \isavar{z{\isacharprime}{\kern0pt}}{\isacharparenright}{\kern0pt}{\isacharsemicolon}{\kern0pt}\ \isaconst{rim{\isacharunderscore}{\kern0pt}kit{\isachardot}{\kern0pt}rim{\isacharunderscore}{\kern0pt}envN}\ \isavar{ent}\ \isavar{{\isasymTheta}}\ \isavar{{\isasymrho}}{\isacharsemicolon}{\kern0pt}\ \isavar{ent}\ \isavar{{\isasymTheta}}\ {\isacharparenleft}{\kern0pt}\isavar{z}\ \isactrlbold N{\isacharparenright}{\kern0pt}{\isacharsemicolon}{\kern0pt}\ \isavar{ent}\ \isavar{{\isasymTheta}}\ {\isacharparenleft}{\kern0pt}\isavar{z{\isacharprime}{\kern0pt}}\ \isactrlbold N{\isacharparenright}{\kern0pt}{\isacharsemicolon}{\kern0pt}\ {\isasymAnd}\isabound{{\isasymTheta}{\isacharprime}{\kern0pt}}{\isachardot}{\kern0pt}\ {\isasymlbrakk}{\isasymAnd}\isabound{{\isasymphi}}{\isachardot}{\kern0pt}\ \isavar{ent}\ \isavar{{\isasymTheta}}\ \isabound{{\isasymphi}}\ {\isasymLongrightarrow}\ \isavar{ent}\ \isabound{{\isasymTheta}{\isacharprime}{\kern0pt}}\ \isabound{{\isasymphi}}{\isacharsemicolon}{\kern0pt}\ \isavar{ent}\ \isabound{{\isasymTheta}{\isacharprime}{\kern0pt}}\ {\isacharparenleft}{\kern0pt}{\isacharparenleft}{\kern0pt}\isaconst{rga{\isachardot}{\kern0pt}cmVal}\ {\isacharparenleft}{\kern0pt}\isaconst{rga{\isachardot}{\kern0pt}dfP{\isadigit{0}}}\ \isavar{z}{\isacharparenright}{\kern0pt}\ \isactrlbold {\isadigit{0}}\ \isactrlbold {\isasymand}\ \isaconst{rga{\isachardot}{\kern0pt}cmVal}\ {\isacharparenleft}{\kern0pt}\isaconst{rga{\isachardot}{\kern0pt}dfP{\isadigit{0}}}\ \isavar{z{\isacharprime}{\kern0pt}}{\isacharparenright}{\kern0pt}\ \isactrlbold {\isadigit{0}}{\isacharparenright}{\kern0pt}\ \isactrlbold {\isasymand}\ \isaconst{rim{\isacharunderscore}{\kern0pt}per}\ \isavar{imp}\ \isavar{A}\ \isavar{{\isasymtau}}\ \isavar{{\isasymrho}}\ {\isacharparenleft}{\kern0pt}\isaconst{rga{\isachardot}{\kern0pt}dfP{\isadigit{1}}}\ \isavar{z}{\isacharparenright}{\kern0pt}\ {\isacharparenleft}{\kern0pt}\isaconst{rga{\isachardot}{\kern0pt}dfP{\isadigit{1}}}\ \isavar{z{\isacharprime}{\kern0pt}}{\isacharparenright}{\kern0pt}{\isacharparenright}{\kern0pt}{\isasymrbrakk}\ {\isasymLongrightarrow}\ \isavar{ent}\ \isabound{{\isasymTheta}{\isacharprime}{\kern0pt}}\ \isavar{c}{\isacharsemicolon}{\kern0pt}\ {\isasymAnd}\isabound{{\isasymTheta}{\isacharprime}{\kern0pt}}{\isachardot}{\kern0pt}\ {\isasymlbrakk}{\isasymAnd}\isabound{{\isasymphi}}{\isachardot}{\kern0pt}\ \isavar{ent}\ \isavar{{\isasymTheta}}\ \isabound{{\isasymphi}}\ {\isasymLongrightarrow}\ \isavar{ent}\ \isabound{{\isasymTheta}{\isacharprime}{\kern0pt}}\ \isabound{{\isasymphi}}{\isacharsemicolon}{\kern0pt}\ \isavar{ent}\ \isabound{{\isasymTheta}{\isacharprime}{\kern0pt}}\ {\isacharparenleft}{\kern0pt}{\isacharparenleft}{\kern0pt}\isaconst{rga{\isachardot}{\kern0pt}cmVal}\ {\isacharparenleft}{\kern0pt}\isaconst{rga{\isachardot}{\kern0pt}dfP{\isadigit{0}}}\ \isavar{z}{\isacharparenright}{\kern0pt}\ {\isacharparenleft}{\kern0pt}\isactrlbold S\ \isactrlbold {\isadigit{0}}{\isacharparenright}{\kern0pt}\ \isactrlbold {\isasymand}\ \isaconst{rga{\isachardot}{\kern0pt}cmVal}\ {\isacharparenleft}{\kern0pt}\isaconst{rga{\isachardot}{\kern0pt}dfP{\isadigit{0}}}\ \isavar{z{\isacharprime}{\kern0pt}}{\isacharparenright}{\kern0pt}\ {\isacharparenleft}{\kern0pt}\isactrlbold S\ \isactrlbold {\isadigit{0}}{\isacharparenright}{\kern0pt}{\isacharparenright}{\kern0pt}\ \isactrlbold {\isasymand}\ \isaconst{rim{\isacharunderscore}{\kern0pt}per}\ \isavar{imp}\ \isavar{B}\ \isavar{{\isasymtau}}\ \isavar{{\isasymrho}}\ {\isacharparenleft}{\kern0pt}\isaconst{rga{\isachardot}{\kern0pt}dfP{\isadigit{1}}}\ \isavar{z}{\isacharparenright}{\kern0pt}\ {\isacharparenleft}{\kern0pt}\isaconst{rga{\isachardot}{\kern0pt}dfP{\isadigit{1}}}\ \isavar{z{\isacharprime}{\kern0pt}}{\isacharparenright}{\kern0pt}{\isacharparenright}{\kern0pt}{\isasymrbrakk}\ {\isasymLongrightarrow}\ \isavar{ent}\ \isabound{{\isasymTheta}{\isacharprime}{\kern0pt}}\ \isavar{c}{\isasymrbrakk}\ {\isasymLongrightarrow}\ \isavar{ent}\ \isavar{{\isasymTheta}}\ \isavar{c}}%
}%
\SNIP{Hybrids-Paper-Statements:thm:rim-psig-holds+1-0}{%
\isakeywordONE{thm}\isamarkupfalse%
\ rim{\isacharunderscore}{\kern0pt}psig{\isacharunderscore}{\kern0pt}holds%
\isanewline%
}%
\SNIP{Hybrids-Paper-Statements:thm:rim-psig-holds+1-1}{%
\isa{\isaconst{rim{\isacharunderscore}{\kern0pt}host}\ \isavar{W}\ \isavar{HS}\ \isavar{ent}\ \isavar{adm}\ \isavar{imp}\ {\isasymLongrightarrow}\ \isaconst{gms{\isacharunderscore}{\kern0pt}psig}\ {\isacharparenleft}{\kern0pt}\isaconst{rim{\isacharunderscore}{\kern0pt}host{\isachardot}{\kern0pt}rim{\isacharunderscore}{\kern0pt}sC}\ \isavar{ent}\ \isavar{adm}\ \isavar{imp}{\isacharparenright}{\kern0pt}\ {\isacharparenleft}{\kern0pt}\isaconst{rim{\isacharunderscore}{\kern0pt}host{\isachardot}{\kern0pt}rim{\isacharunderscore}{\kern0pt}sT}\ \isavar{ent}\ \isavar{adm}\ \isavar{imp}{\isacharparenright}{\kern0pt}\ {\isacharparenleft}{\kern0pt}\isaconst{rim{\isacharunderscore}{\kern0pt}host{\isachardot}{\kern0pt}rim{\isacharunderscore}{\kern0pt}sTE}\ \isavar{ent}\ \isavar{adm}\ \isavar{imp}{\isacharparenright}{\kern0pt}\ {\isacharparenleft}{\kern0pt}\isaconst{rim{\isacharunderscore}{\kern0pt}host{\isachardot}{\kern0pt}rim{\isacharunderscore}{\kern0pt}sE}\ \isavar{ent}\ \isavar{adm}\ \isavar{imp}{\isacharparenright}{\kern0pt}\ {\isacharparenleft}{\kern0pt}\isaconst{rim{\isacharunderscore}{\kern0pt}host{\isachardot}{\kern0pt}rim{\isacharunderscore}{\kern0pt}sEE}\ \isavar{ent}\ \isavar{adm}\ \isavar{imp}{\isacharparenright}{\kern0pt}\ {\isacharparenleft}{\kern0pt}{\isacharhash}{\kern0pt}{\isacharparenright}{\kern0pt}\ {\isacharbrackleft}{\kern0pt}{\isacharbrackright}{\kern0pt}\ \isaconst{gms{\isacharunderscore}{\kern0pt}subT}\ \isaconst{gms{\isacharunderscore}{\kern0pt}subO}\ \isaconst{gmsV}\ \isaconst{gml{\isacharunderscore}{\kern0pt}subT}\ \isaconst{gml{\isacharunderscore}{\kern0pt}subO}\ \isaconst{gmlV}\ \isaconst{gml{\isacharunderscore}{\kern0pt}liftT}\ \isaconst{gml{\isacharunderscore}{\kern0pt}liftO}\ \isaconst{gml{\isacharunderscore}{\kern0pt}instT}\ \isaconst{gml{\isacharunderscore}{\kern0pt}instO}\ \isaconst{gml{\isacharunderscore}{\kern0pt}inst{\isadigit{2}}O}\ \isaconst{gms{\isacharunderscore}{\kern0pt}erT}\ \isaconst{gms{\isacharunderscore}{\kern0pt}erO}}%
}%
\SNIP{Hybrids-Paper-Statements:thm:rim-recP+1-0}{%
\isakeywordONE{thm}\isamarkupfalse%
\ rim{\isacharunderscore}{\kern0pt}recP%
\isanewline%
}%
\SNIP{Hybrids-Paper-Statements:thm:rim-recP+1-1}{%
\isa{{\isasymlbrakk}\isaconst{rim{\isacharunderscore}{\kern0pt}host}\ \isavar{W}\ \isavar{HS}\ \isavar{ent}\ \isavar{adm}\ \isavar{imp}{\isacharsemicolon}{\kern0pt}\ \isaconst{rim{\isacharunderscore}{\kern0pt}host{\isachardot}{\kern0pt}rim{\isacharunderscore}{\kern0pt}KC}\ \isavar{ent}\ \isavar{adm}\ \isavar{imp}\ \isavar{{\isasymDelta}}{\isacharsemicolon}{\kern0pt}\ \isaconst{rim{\isacharunderscore}{\kern0pt}host{\isachardot}{\kern0pt}rim{\isacharunderscore}{\kern0pt}KT}\ \isavar{ent}\ \isavar{adm}\ \isavar{imp}\ {\isacharparenleft}{\kern0pt}\isaconst{gmsNat}\ {\isacharhash}{\kern0pt}\ \isavar{{\isasymDelta}}{\isacharparenright}{\kern0pt}\ \isavar{Zm}{\isacharsemicolon}{\kern0pt}\ \isaconst{rim{\isacharunderscore}{\kern0pt}host{\isachardot}{\kern0pt}rim{\isacharunderscore}{\kern0pt}Rel}\ \isavar{ent}\ \isavar{imp}\ \isavar{{\isasymTheta}}\ \isavar{{\isasymDelta}}\ \isavar{{\isasymtau}}\ \isavar{{\isasymrho}}\ \isavar{{\isasymtau}{\isacharprime}{\kern0pt}}\ \isavar{{\isasymrho}{\isacharprime}{\kern0pt}}{\isacharsemicolon}{\kern0pt}\ \isaconst{rim{\isacharunderscore}{\kern0pt}host{\isachardot}{\kern0pt}rim{\isacharunderscore}{\kern0pt}sEE}\ \isavar{ent}\ \isavar{adm}\ \isavar{imp}\ \isavar{{\isasymDelta}}\ \isavar{y}\ \isavar{y{\isacharprime}{\kern0pt}}\ {\isacharparenleft}{\kern0pt}\isaconst{gms{\isacharunderscore}{\kern0pt}subT}\ {\isacharparenleft}{\kern0pt}\isaconst{case{\isacharunderscore}{\kern0pt}nat}\ \isaconst{gmsZero}\ \isaconst{gmsV}{\isacharparenright}{\kern0pt}\ \isavar{Zm}{\isacharparenright}{\kern0pt}{\isacharsemicolon}{\kern0pt}\ \isaconst{rim{\isacharunderscore}{\kern0pt}host{\isachardot}{\kern0pt}rim{\isacharunderscore}{\kern0pt}sEE}\ \isavar{ent}\ \isavar{adm}\ \isavar{imp}\ {\isacharparenleft}{\kern0pt}\isavar{Zm}\ {\isacharhash}{\kern0pt}\ \isaconst{gmsNat}\ {\isacharhash}{\kern0pt}\ \isavar{{\isasymDelta}}{\isacharparenright}{\kern0pt}\ \isavar{z}\ \isavar{z{\isacharprime}{\kern0pt}}\ {\isacharparenleft}{\kern0pt}\isaconst{gms{\isacharunderscore}{\kern0pt}subT}\ {\isacharparenleft}{\kern0pt}\isaconst{case{\isacharunderscore}{\kern0pt}nat}\ {\isacharparenleft}{\kern0pt}\isaconst{gmsSuc}\ {\isacharparenleft}{\kern0pt}\isaconst{gmsV}\ {\isacharparenleft}{\kern0pt}\isaconst{Suc}\ {\isadigit{0}}{\isacharparenright}{\kern0pt}{\isacharparenright}{\kern0pt}{\isacharparenright}{\kern0pt}\ {\isacharparenleft}{\kern0pt}{\isasymlambda}\isabound{i}{\isachardot}{\kern0pt}\ \isaconst{gmsV}\ {\isacharparenleft}{\kern0pt}\isaconst{Suc}\ {\isacharparenleft}{\kern0pt}\isaconst{Suc}\ \isabound{i}{\isacharparenright}{\kern0pt}{\isacharparenright}{\kern0pt}{\isacharparenright}{\kern0pt}{\isacharparenright}{\kern0pt}\ \isavar{Zm}{\isacharparenright}{\kern0pt}{\isacharsemicolon}{\kern0pt}\ \isavar{ent}\ \isavar{{\isasymTheta}}\ {\isacharparenleft}{\kern0pt}\isavar{n}\ \isactrlbold N{\isacharparenright}{\kern0pt}{\isasymrbrakk}\ {\isasymLongrightarrow}\ \isavar{ent}\ \isavar{{\isasymTheta}}\ {\isacharparenleft}{\kern0pt}\isaconst{rim{\isacharunderscore}{\kern0pt}per}\ \isavar{imp}\ \isavar{Zm}\ {\isacharparenleft}{\kern0pt}\isaconst{gms{\isacharunderscore}{\kern0pt}upS}\ \isavar{{\isasymtau}}{\isacharparenright}{\kern0pt}\ {\isacharparenleft}{\kern0pt}\isaconst{rga{\isachardot}{\kern0pt}cmNum}\ \isavar{n}\ {\isacharhash}{\kern0pt}\ \isavar{{\isasymrho}}{\isacharparenright}{\kern0pt}\ {\isacharparenleft}{\kern0pt}\isaconst{rga{\isachardot}{\kern0pt}gmkRc}\ {\isacharparenleft}{\kern0pt}\isaconst{rga{\isachardot}{\kern0pt}cmNum}\ \isavar{n}{\isacharparenright}{\kern0pt}\ {\isacharparenleft}{\kern0pt}\isaconst{rga{\isachardot}{\kern0pt}gmkC}\ {\isacharparenleft}{\kern0pt}\isaconst{gms{\isacharunderscore}{\kern0pt}subO}\ \isavar{{\isasymtau}}\ \isavar{y}{\isacharparenright}{\kern0pt}\ \isavar{{\isasymrho}}{\isacharparenright}{\kern0pt}\ {\isacharparenleft}{\kern0pt}\isaconst{rga{\isachardot}{\kern0pt}gmkC}\ {\isacharparenleft}{\kern0pt}\isaconst{gms{\isacharunderscore}{\kern0pt}subO}\ \isavar{{\isasymtau}}\ {\isacharparenleft}{\kern0pt}\isaconst{gmsLam}\ {\isacharparenleft}{\kern0pt}\isaconst{gmsLam}\ \isavar{z}{\isacharparenright}{\kern0pt}{\isacharparenright}{\kern0pt}{\isacharparenright}{\kern0pt}\ \isavar{{\isasymrho}}{\isacharparenright}{\kern0pt}{\isacharparenright}{\kern0pt}\ {\isacharparenleft}{\kern0pt}\isaconst{rga{\isachardot}{\kern0pt}gmkRc}\ {\isacharparenleft}{\kern0pt}\isaconst{rga{\isachardot}{\kern0pt}cmNum}\ \isavar{n}{\isacharparenright}{\kern0pt}\ {\isacharparenleft}{\kern0pt}\isaconst{rga{\isachardot}{\kern0pt}gmkC}\ {\isacharparenleft}{\kern0pt}\isaconst{gms{\isacharunderscore}{\kern0pt}subO}\ \isavar{{\isasymtau}{\isacharprime}{\kern0pt}}\ \isavar{y{\isacharprime}{\kern0pt}}{\isacharparenright}{\kern0pt}\ \isavar{{\isasymrho}{\isacharprime}{\kern0pt}}{\isacharparenright}{\kern0pt}\ {\isacharparenleft}{\kern0pt}\isaconst{rga{\isachardot}{\kern0pt}gmkC}\ {\isacharparenleft}{\kern0pt}\isaconst{gms{\isacharunderscore}{\kern0pt}subO}\ \isavar{{\isasymtau}{\isacharprime}{\kern0pt}}\ {\isacharparenleft}{\kern0pt}\isaconst{gmsLam}\ {\isacharparenleft}{\kern0pt}\isaconst{gmsLam}\ \isavar{z{\isacharprime}{\kern0pt}}{\isacharparenright}{\kern0pt}{\isacharparenright}{\kern0pt}{\isacharparenright}{\kern0pt}\ \isavar{{\isasymrho}{\isacharprime}{\kern0pt}}{\isacharparenright}{\kern0pt}{\isacharparenright}{\kern0pt}{\isacharparenright}{\kern0pt}}%
}%
\SNIP{Hybrids-Paper-Statements:thm:rim-sE-D+1-0}{%
\isakeywordONE{thm}\isamarkupfalse%
\ rim{\isacharunderscore}{\kern0pt}sE{\isacharunderscore}{\kern0pt}D%
\isanewline%
}%
\SNIP{Hybrids-Paper-Statements:thm:rim-sE-D+1-1}{%
\isa{{\isasymlbrakk}\isaconst{rim{\isacharunderscore}{\kern0pt}host}\ \isavar{W}\ \isavar{HS}\ \isavar{ent}\ \isavar{adm}\ \isavar{imp}{\isacharsemicolon}{\kern0pt}\ \isaconst{rim{\isacharunderscore}{\kern0pt}host{\isachardot}{\kern0pt}rim{\isacharunderscore}{\kern0pt}sE}\ \isavar{ent}\ \isavar{adm}\ \isavar{imp}\ \isavar{{\isasymDelta}}\ \isavar{a}\ \isavar{X}{\isacharsemicolon}{\kern0pt}\ \isaconst{rim{\isacharunderscore}{\kern0pt}host{\isachardot}{\kern0pt}rim{\isacharunderscore}{\kern0pt}Rel}\ \isavar{ent}\ \isavar{imp}\ \isavar{{\isasymTheta}}\ \isavar{{\isasymDelta}}\ \isavar{{\isasymtau}}\ \isavar{{\isasymrho}}\ \isavar{{\isasymtau}{\isacharprime}{\kern0pt}}\ \isavar{{\isasymrho}{\isacharprime}{\kern0pt}}{\isasymrbrakk}\ {\isasymLongrightarrow}\ \isavar{ent}\ \isavar{{\isasymTheta}}\ {\isacharparenleft}{\kern0pt}\isaconst{rim{\isacharunderscore}{\kern0pt}per}\ \isavar{imp}\ \isavar{X}\ \isavar{{\isasymtau}}\ \isavar{{\isasymrho}}\ {\isacharparenleft}{\kern0pt}\isaconst{rga{\isachardot}{\kern0pt}gmkC}\ {\isacharparenleft}{\kern0pt}\isaconst{gms{\isacharunderscore}{\kern0pt}subO}\ \isavar{{\isasymtau}}\ \isavar{a}{\isacharparenright}{\kern0pt}\ \isavar{{\isasymrho}}{\isacharparenright}{\kern0pt}\ {\isacharparenleft}{\kern0pt}\isaconst{rga{\isachardot}{\kern0pt}gmkC}\ {\isacharparenleft}{\kern0pt}\isaconst{gms{\isacharunderscore}{\kern0pt}subO}\ \isavar{{\isasymtau}{\isacharprime}{\kern0pt}}\ \isavar{a}{\isacharparenright}{\kern0pt}\ \isavar{{\isasymrho}{\isacharprime}{\kern0pt}}{\isacharparenright}{\kern0pt}{\isacharparenright}{\kern0pt}}%
}%
\SNIP{Hybrids-Paper-Statements:thm:rim-sT-wk+1-0}{%
\isakeywordONE{thm}\isamarkupfalse%
\ rim{\isacharunderscore}{\kern0pt}sT{\isacharunderscore}{\kern0pt}wk%
\isanewline%
}%
\SNIP{Hybrids-Paper-Statements:thm:rim-sT-wk+1-1}{%
\isa{{\isasymlbrakk}\isaconst{rim{\isacharunderscore}{\kern0pt}host}\ \isavar{W}\ \isavar{HS}\ \isavar{ent}\ \isavar{adm}\ \isavar{imp}{\isacharsemicolon}{\kern0pt}\ \isaconst{rim{\isacharunderscore}{\kern0pt}host{\isachardot}{\kern0pt}rim{\isacharunderscore}{\kern0pt}sT}\ \isavar{ent}\ \isavar{adm}\ \isavar{imp}\ \isavar{{\isasymDelta}}\ \isavar{X}{\isacharsemicolon}{\kern0pt}\ \isaconst{rim{\isacharunderscore}{\kern0pt}host{\isachardot}{\kern0pt}rim{\isacharunderscore}{\kern0pt}sT}\ \isavar{ent}\ \isavar{adm}\ \isavar{imp}\ \isavar{{\isasymDelta}}\ \isavar{Y}{\isasymrbrakk}\ {\isasymLongrightarrow}\ \isaconst{rim{\isacharunderscore}{\kern0pt}host{\isachardot}{\kern0pt}rim{\isacharunderscore}{\kern0pt}sT}\ \isavar{ent}\ \isavar{adm}\ \isavar{imp}\ {\isacharparenleft}{\kern0pt}\isavar{Y}\ {\isacharhash}{\kern0pt}\ \isavar{{\isasymDelta}}{\isacharparenright}{\kern0pt}\ {\isacharparenleft}{\kern0pt}\isaconst{gms{\isacharunderscore}{\kern0pt}subT}\ {\isacharparenleft}{\kern0pt}{\isasymlambda}\isabound{j}{\isachardot}{\kern0pt}\ \isaconst{gmsV}\ {\isacharparenleft}{\kern0pt}\isaconst{Suc}\ \isabound{j}{\isacharparenright}{\kern0pt}{\isacharparenright}{\kern0pt}\ \isavar{X}{\isacharparenright}{\kern0pt}}%
}%
\SNIP{Hybrids-Paper-Statements:thm:rim-s-appE+1-0}{%
\isakeywordONE{thm}\isamarkupfalse%
\ rim{\isacharunderscore}{\kern0pt}s{\isacharunderscore}{\kern0pt}appE%
\isanewline%
}%
\SNIP{Hybrids-Paper-Statements:thm:rim-s-appE+1-1}{%
\isa{{\isasymlbrakk}\isaconst{rim{\isacharunderscore}{\kern0pt}host}\ \isavar{W}\ \isavar{HS}\ \isavar{ent}\ \isavar{adm}\ \isavar{imp}{\isacharsemicolon}{\kern0pt}\ \isaconst{rim{\isacharunderscore}{\kern0pt}host{\isachardot}{\kern0pt}rim{\isacharunderscore}{\kern0pt}sE}\ \isavar{ent}\ \isavar{adm}\ \isavar{imp}\ \isavar{{\isasymDelta}}\ \isavar{w}\ {\isacharparenleft}{\kern0pt}\isaconst{gmsPi}\ \isavar{X}\ \isavar{Y}{\isacharparenright}{\kern0pt}{\isacharsemicolon}{\kern0pt}\ \isaconst{rim{\isacharunderscore}{\kern0pt}host{\isachardot}{\kern0pt}rim{\isacharunderscore}{\kern0pt}sE}\ \isavar{ent}\ \isavar{adm}\ \isavar{imp}\ \isavar{{\isasymDelta}}\ \isavar{x}\ \isavar{X}{\isacharsemicolon}{\kern0pt}\ \isaconst{rim{\isacharunderscore}{\kern0pt}host{\isachardot}{\kern0pt}rim{\isacharunderscore}{\kern0pt}sT}\ \isavar{ent}\ \isavar{adm}\ \isavar{imp}\ \isavar{{\isasymDelta}}\ {\isacharparenleft}{\kern0pt}\isaconst{gms{\isacharunderscore}{\kern0pt}subT}\ {\isacharparenleft}{\kern0pt}\isaconst{case{\isacharunderscore}{\kern0pt}nat}\ \isavar{x}\ \isaconst{gmsV}{\isacharparenright}{\kern0pt}\ \isavar{Y}{\isacharparenright}{\kern0pt}{\isasymrbrakk}\ {\isasymLongrightarrow}\ \isaconst{rim{\isacharunderscore}{\kern0pt}host{\isachardot}{\kern0pt}rim{\isacharunderscore}{\kern0pt}sE}\ \isavar{ent}\ \isavar{adm}\ \isavar{imp}\ \isavar{{\isasymDelta}}\ {\isacharparenleft}{\kern0pt}\isaconst{gmsApp}\ \isavar{w}\ \isavar{x}{\isacharparenright}{\kern0pt}\ {\isacharparenleft}{\kern0pt}\isaconst{gms{\isacharunderscore}{\kern0pt}subT}\ {\isacharparenleft}{\kern0pt}\isaconst{case{\isacharunderscore}{\kern0pt}nat}\ \isavar{x}\ \isaconst{gmsV}{\isacharparenright}{\kern0pt}\ \isavar{Y}{\isacharparenright}{\kern0pt}}%
}%
\SNIP{Hybrids-Paper-Statements:thm:rim-s-appEq+1-0}{%
\isakeywordONE{thm}\isamarkupfalse%
\ rim{\isacharunderscore}{\kern0pt}s{\isacharunderscore}{\kern0pt}appEq%
\isanewline%
}%
\SNIP{Hybrids-Paper-Statements:thm:rim-s-appEq+1-1}{%
\isa{{\isasymlbrakk}\isaconst{rim{\isacharunderscore}{\kern0pt}host}\ \isavar{W}\ \isavar{HS}\ \isavar{ent}\ \isavar{adm}\ \isavar{imp}{\isacharsemicolon}{\kern0pt}\ \isaconst{rim{\isacharunderscore}{\kern0pt}host{\isachardot}{\kern0pt}rim{\isacharunderscore}{\kern0pt}sEE}\ \isavar{ent}\ \isavar{adm}\ \isavar{imp}\ \isavar{{\isasymDelta}}\ \isavar{w}\ \isavar{w{\isacharprime}{\kern0pt}}\ {\isacharparenleft}{\kern0pt}\isaconst{gmsPi}\ \isavar{X}\ \isavar{Y}{\isacharparenright}{\kern0pt}{\isacharsemicolon}{\kern0pt}\ \isaconst{rim{\isacharunderscore}{\kern0pt}host{\isachardot}{\kern0pt}rim{\isacharunderscore}{\kern0pt}sEE}\ \isavar{ent}\ \isavar{adm}\ \isavar{imp}\ \isavar{{\isasymDelta}}\ \isavar{x}\ \isavar{x{\isacharprime}{\kern0pt}}\ \isavar{X}{\isacharsemicolon}{\kern0pt}\ \isaconst{rim{\isacharunderscore}{\kern0pt}host{\isachardot}{\kern0pt}rim{\isacharunderscore}{\kern0pt}sT}\ \isavar{ent}\ \isavar{adm}\ \isavar{imp}\ \isavar{{\isasymDelta}}\ {\isacharparenleft}{\kern0pt}\isaconst{gms{\isacharunderscore}{\kern0pt}subT}\ {\isacharparenleft}{\kern0pt}\isaconst{case{\isacharunderscore}{\kern0pt}nat}\ \isavar{x}\ \isaconst{gmsV}{\isacharparenright}{\kern0pt}\ \isavar{Y}{\isacharparenright}{\kern0pt}{\isasymrbrakk}\ {\isasymLongrightarrow}\ \isaconst{rim{\isacharunderscore}{\kern0pt}host{\isachardot}{\kern0pt}rim{\isacharunderscore}{\kern0pt}sEE}\ \isavar{ent}\ \isavar{adm}\ \isavar{imp}\ \isavar{{\isasymDelta}}\ {\isacharparenleft}{\kern0pt}\isaconst{gmsApp}\ \isavar{w}\ \isavar{x}{\isacharparenright}{\kern0pt}\ {\isacharparenleft}{\kern0pt}\isaconst{gmsApp}\ \isavar{w{\isacharprime}{\kern0pt}}\ \isavar{x{\isacharprime}{\kern0pt}}{\isacharparenright}{\kern0pt}\ {\isacharparenleft}{\kern0pt}\isaconst{gms{\isacharunderscore}{\kern0pt}subT}\ {\isacharparenleft}{\kern0pt}\isaconst{case{\isacharunderscore}{\kern0pt}nat}\ \isavar{x}\ \isaconst{gmsV}{\isacharparenright}{\kern0pt}\ \isavar{Y}{\isacharparenright}{\kern0pt}}%
}%
\SNIP{Hybrids-Paper-Statements:thm:rim-s-beta+1-0}{%
\isakeywordONE{thm}\isamarkupfalse%
\ rim{\isacharunderscore}{\kern0pt}s{\isacharunderscore}{\kern0pt}beta%
\isanewline%
}%
\SNIP{Hybrids-Paper-Statements:thm:rim-s-beta+1-1}{%
\isa{{\isasymlbrakk}\isaconst{rim{\isacharunderscore}{\kern0pt}host}\ \isavar{W}\ \isavar{HS}\ \isavar{ent}\ \isavar{adm}\ \isavar{imp}{\isacharsemicolon}{\kern0pt}\ \isaconst{rim{\isacharunderscore}{\kern0pt}host{\isachardot}{\kern0pt}rim{\isacharunderscore}{\kern0pt}sE}\ \isavar{ent}\ \isavar{adm}\ \isavar{imp}\ \isavar{{\isasymDelta}}\ \isavar{x}\ \isavar{X}{\isacharsemicolon}{\kern0pt}\ \isaconst{rim{\isacharunderscore}{\kern0pt}host{\isachardot}{\kern0pt}rim{\isacharunderscore}{\kern0pt}sE}\ \isavar{ent}\ \isavar{adm}\ \isavar{imp}\ {\isacharparenleft}{\kern0pt}\isavar{X}\ {\isacharhash}{\kern0pt}\ \isavar{{\isasymDelta}}{\isacharparenright}{\kern0pt}\ \isavar{y}\ \isavar{Y}{\isacharsemicolon}{\kern0pt}\ \isaconst{rim{\isacharunderscore}{\kern0pt}host{\isachardot}{\kern0pt}rim{\isacharunderscore}{\kern0pt}sT}\ \isavar{ent}\ \isavar{adm}\ \isavar{imp}\ \isavar{{\isasymDelta}}\ {\isacharparenleft}{\kern0pt}\isaconst{gms{\isacharunderscore}{\kern0pt}subT}\ {\isacharparenleft}{\kern0pt}\isaconst{case{\isacharunderscore}{\kern0pt}nat}\ \isavar{x}\ \isaconst{gmsV}{\isacharparenright}{\kern0pt}\ \isavar{Y}{\isacharparenright}{\kern0pt}{\isasymrbrakk}\ {\isasymLongrightarrow}\ \isaconst{rim{\isacharunderscore}{\kern0pt}host{\isachardot}{\kern0pt}rim{\isacharunderscore}{\kern0pt}sEE}\ \isavar{ent}\ \isavar{adm}\ \isavar{imp}\ \isavar{{\isasymDelta}}\ {\isacharparenleft}{\kern0pt}\isaconst{gmsApp}\ {\isacharparenleft}{\kern0pt}\isaconst{gmsLam}\ \isavar{y}{\isacharparenright}{\kern0pt}\ \isavar{x}{\isacharparenright}{\kern0pt}\ {\isacharparenleft}{\kern0pt}\isaconst{gms{\isacharunderscore}{\kern0pt}subO}\ {\isacharparenleft}{\kern0pt}\isaconst{case{\isacharunderscore}{\kern0pt}nat}\ \isavar{x}\ \isaconst{gmsV}{\isacharparenright}{\kern0pt}\ \isavar{y}{\isacharparenright}{\kern0pt}\ {\isacharparenleft}{\kern0pt}\isaconst{gms{\isacharunderscore}{\kern0pt}subT}\ {\isacharparenleft}{\kern0pt}\isaconst{case{\isacharunderscore}{\kern0pt}nat}\ \isavar{x}\ \isaconst{gmsV}{\isacharparenright}{\kern0pt}\ \isavar{Y}{\isacharparenright}{\kern0pt}}%
}%
\SNIP{Hybrids-Paper-Statements:thm:rim-s-conv+1-0}{%
\isakeywordONE{thm}\isamarkupfalse%
\ rim{\isacharunderscore}{\kern0pt}s{\isacharunderscore}{\kern0pt}conv%
\isanewline%
}%
\SNIP{Hybrids-Paper-Statements:thm:rim-s-conv+1-1}{%
\isa{{\isasymlbrakk}\isaconst{rim{\isacharunderscore}{\kern0pt}host}\ \isavar{W}\ \isavar{HS}\ \isavar{ent}\ \isavar{adm}\ \isavar{imp}{\isacharsemicolon}{\kern0pt}\ \isaconst{rim{\isacharunderscore}{\kern0pt}host{\isachardot}{\kern0pt}rim{\isacharunderscore}{\kern0pt}sE}\ \isavar{ent}\ \isavar{adm}\ \isavar{imp}\ \isavar{{\isasymDelta}}\ \isavar{x}\ \isavar{X}{\isacharsemicolon}{\kern0pt}\ \isaconst{rim{\isacharunderscore}{\kern0pt}host{\isachardot}{\kern0pt}rim{\isacharunderscore}{\kern0pt}sTE}\ \isavar{ent}\ \isavar{adm}\ \isavar{imp}\ \isavar{{\isasymDelta}}\ \isavar{X}\ \isavar{Y}{\isacharsemicolon}{\kern0pt}\ \isaconst{rim{\isacharunderscore}{\kern0pt}host{\isachardot}{\kern0pt}rim{\isacharunderscore}{\kern0pt}sT}\ \isavar{ent}\ \isavar{adm}\ \isavar{imp}\ \isavar{{\isasymDelta}}\ \isavar{Y}{\isasymrbrakk}\ {\isasymLongrightarrow}\ \isaconst{rim{\isacharunderscore}{\kern0pt}host{\isachardot}{\kern0pt}rim{\isacharunderscore}{\kern0pt}sE}\ \isavar{ent}\ \isavar{adm}\ \isavar{imp}\ \isavar{{\isasymDelta}}\ \isavar{x}\ \isavar{Y}}%
}%
\SNIP{Hybrids-Paper-Statements:thm:rim-s-convEq+1-0}{%
\isakeywordONE{thm}\isamarkupfalse%
\ rim{\isacharunderscore}{\kern0pt}s{\isacharunderscore}{\kern0pt}convEq%
\isanewline%
}%
\SNIP{Hybrids-Paper-Statements:thm:rim-s-convEq+1-1}{%
\isa{{\isasymlbrakk}\isaconst{rim{\isacharunderscore}{\kern0pt}host}\ \isavar{W}\ \isavar{HS}\ \isavar{ent}\ \isavar{adm}\ \isavar{imp}{\isacharsemicolon}{\kern0pt}\ \isaconst{rim{\isacharunderscore}{\kern0pt}host{\isachardot}{\kern0pt}rim{\isacharunderscore}{\kern0pt}sEE}\ \isavar{ent}\ \isavar{adm}\ \isavar{imp}\ \isavar{{\isasymDelta}}\ \isavar{x}\ \isavar{y}\ \isavar{X}{\isacharsemicolon}{\kern0pt}\ \isaconst{rim{\isacharunderscore}{\kern0pt}host{\isachardot}{\kern0pt}rim{\isacharunderscore}{\kern0pt}sTE}\ \isavar{ent}\ \isavar{adm}\ \isavar{imp}\ \isavar{{\isasymDelta}}\ \isavar{X}\ \isavar{Y}{\isacharsemicolon}{\kern0pt}\ \isaconst{rim{\isacharunderscore}{\kern0pt}host{\isachardot}{\kern0pt}rim{\isacharunderscore}{\kern0pt}sT}\ \isavar{ent}\ \isavar{adm}\ \isavar{imp}\ \isavar{{\isasymDelta}}\ \isavar{Y}{\isasymrbrakk}\ {\isasymLongrightarrow}\ \isaconst{rim{\isacharunderscore}{\kern0pt}host{\isachardot}{\kern0pt}rim{\isacharunderscore}{\kern0pt}sEE}\ \isavar{ent}\ \isavar{adm}\ \isavar{imp}\ \isavar{{\isasymDelta}}\ \isavar{x}\ \isavar{y}\ \isavar{Y}}%
}%
\SNIP{Hybrids-Paper-Statements:thm:rim-s-elTrans+1-0}{%
\isakeywordONE{thm}\isamarkupfalse%
\ rim{\isacharunderscore}{\kern0pt}s{\isacharunderscore}{\kern0pt}elTrans%
\isanewline%
}%
\SNIP{Hybrids-Paper-Statements:thm:rim-s-elTrans+1-1}{%
\isa{{\isasymlbrakk}\isaconst{rim{\isacharunderscore}{\kern0pt}host}\ \isavar{W}\ \isavar{HS}\ \isavar{ent}\ \isavar{adm}\ \isavar{imp}{\isacharsemicolon}{\kern0pt}\ \isaconst{rim{\isacharunderscore}{\kern0pt}host{\isachardot}{\kern0pt}rim{\isacharunderscore}{\kern0pt}sEE}\ \isavar{ent}\ \isavar{adm}\ \isavar{imp}\ \isavar{{\isasymDelta}}\ \isavar{x}\ \isavar{y}\ \isavar{X}{\isacharsemicolon}{\kern0pt}\ \isaconst{rim{\isacharunderscore}{\kern0pt}host{\isachardot}{\kern0pt}rim{\isacharunderscore}{\kern0pt}sEE}\ \isavar{ent}\ \isavar{adm}\ \isavar{imp}\ \isavar{{\isasymDelta}}\ \isavar{y}\ \isavar{z}\ \isavar{X}{\isacharsemicolon}{\kern0pt}\ \isaconst{rim{\isacharunderscore}{\kern0pt}host{\isachardot}{\kern0pt}rim{\isacharunderscore}{\kern0pt}sT}\ \isavar{ent}\ \isavar{adm}\ \isavar{imp}\ \isavar{{\isasymDelta}}\ \isavar{X}{\isasymrbrakk}\ {\isasymLongrightarrow}\ \isaconst{rim{\isacharunderscore}{\kern0pt}host{\isachardot}{\kern0pt}rim{\isacharunderscore}{\kern0pt}sEE}\ \isavar{ent}\ \isavar{adm}\ \isavar{imp}\ \isavar{{\isasymDelta}}\ \isavar{x}\ \isavar{z}\ \isavar{X}}%
}%
\SNIP{Hybrids-Paper-Statements:thm:rim-s-emp+1-0}{%
\isakeywordONE{thm}\isamarkupfalse%
\ rim{\isacharunderscore}{\kern0pt}s{\isacharunderscore}{\kern0pt}emp%
\isanewline%
}%
\SNIP{Hybrids-Paper-Statements:thm:rim-s-emp+1-1}{%
\isa{\isaconst{rim{\isacharunderscore}{\kern0pt}host}\ \isavar{W}\ \isavar{HS}\ \isavar{ent}\ \isavar{adm}\ \isavar{imp}\ {\isasymLongrightarrow}\ \isaconst{rim{\isacharunderscore}{\kern0pt}host{\isachardot}{\kern0pt}rim{\isacharunderscore}{\kern0pt}sC}\ \isavar{ent}\ \isavar{adm}\ \isavar{imp}\ {\isacharbrackleft}{\kern0pt}{\isacharbrackright}{\kern0pt}}%
}%
\SNIP{Hybrids-Paper-Statements:thm:rim-s-eta+1-0}{%
\isakeywordONE{thm}\isamarkupfalse%
\ rim{\isacharunderscore}{\kern0pt}s{\isacharunderscore}{\kern0pt}eta%
\isanewline%
}%
\SNIP{Hybrids-Paper-Statements:thm:rim-s-eta+1-1}{%
\isa{{\isasymlbrakk}\isaconst{rim{\isacharunderscore}{\kern0pt}host}\ \isavar{W}\ \isavar{HS}\ \isavar{ent}\ \isavar{adm}\ \isavar{imp}{\isacharsemicolon}{\kern0pt}\ \isaconst{rim{\isacharunderscore}{\kern0pt}host{\isachardot}{\kern0pt}rim{\isacharunderscore}{\kern0pt}sE}\ \isavar{ent}\ \isavar{adm}\ \isavar{imp}\ \isavar{{\isasymDelta}}\ \isavar{w}\ {\isacharparenleft}{\kern0pt}\isaconst{gmsPi}\ \isavar{X}\ \isavar{Y}{\isacharparenright}{\kern0pt}{\isacharsemicolon}{\kern0pt}\ \isaconst{rim{\isacharunderscore}{\kern0pt}host{\isachardot}{\kern0pt}rim{\isacharunderscore}{\kern0pt}sT}\ \isavar{ent}\ \isavar{adm}\ \isavar{imp}\ \isavar{{\isasymDelta}}\ {\isacharparenleft}{\kern0pt}\isaconst{gmsPi}\ \isavar{X}\ \isavar{Y}{\isacharparenright}{\kern0pt}{\isasymrbrakk}\ {\isasymLongrightarrow}\ \isaconst{rim{\isacharunderscore}{\kern0pt}host{\isachardot}{\kern0pt}rim{\isacharunderscore}{\kern0pt}sEE}\ \isavar{ent}\ \isavar{adm}\ \isavar{imp}\ \isavar{{\isasymDelta}}\ {\isacharparenleft}{\kern0pt}\isaconst{gmsLam}\ {\isacharparenleft}{\kern0pt}\isaconst{gmsApp}\ {\isacharparenleft}{\kern0pt}\isaconst{gms{\isacharunderscore}{\kern0pt}subO}\ {\isacharparenleft}{\kern0pt}{\isasymlambda}\isabound{j}{\isachardot}{\kern0pt}\ \isaconst{gmsV}\ {\isacharparenleft}{\kern0pt}\isaconst{Suc}\ \isabound{j}{\isacharparenright}{\kern0pt}{\isacharparenright}{\kern0pt}\ \isavar{w}{\isacharparenright}{\kern0pt}\ {\isacharparenleft}{\kern0pt}\isaconst{gmsV}\ {\isadigit{0}}{\isacharparenright}{\kern0pt}{\isacharparenright}{\kern0pt}{\isacharparenright}{\kern0pt}\ \isavar{w}\ {\isacharparenleft}{\kern0pt}\isaconst{gmsPi}\ \isavar{X}\ \isavar{Y}{\isacharparenright}{\kern0pt}}%
}%
\SNIP{Hybrids-Paper-Statements:thm:rim-s-ext+1-0}{%
\isakeywordONE{thm}\isamarkupfalse%
\ rim{\isacharunderscore}{\kern0pt}s{\isacharunderscore}{\kern0pt}ext%
\isanewline%
}%
\SNIP{Hybrids-Paper-Statements:thm:rim-s-ext+1-1}{%
\isa{{\isasymlbrakk}\isaconst{rim{\isacharunderscore}{\kern0pt}host}\ \isavar{W}\ \isavar{HS}\ \isavar{ent}\ \isavar{adm}\ \isavar{imp}{\isacharsemicolon}{\kern0pt}\ \isaconst{rim{\isacharunderscore}{\kern0pt}host{\isachardot}{\kern0pt}rim{\isacharunderscore}{\kern0pt}sC}\ \isavar{ent}\ \isavar{adm}\ \isavar{imp}\ \isavar{{\isasymDelta}}{\isacharsemicolon}{\kern0pt}\ \isaconst{rim{\isacharunderscore}{\kern0pt}host{\isachardot}{\kern0pt}rim{\isacharunderscore}{\kern0pt}sT}\ \isavar{ent}\ \isavar{adm}\ \isavar{imp}\ \isavar{{\isasymDelta}}\ \isavar{X}{\isasymrbrakk}\ {\isasymLongrightarrow}\ \isaconst{rim{\isacharunderscore}{\kern0pt}host{\isachardot}{\kern0pt}rim{\isacharunderscore}{\kern0pt}sC}\ \isavar{ent}\ \isavar{adm}\ \isavar{imp}\ {\isacharparenleft}{\kern0pt}\isavar{X}\ {\isacharhash}{\kern0pt}\ \isavar{{\isasymDelta}}{\isacharparenright}{\kern0pt}}%
}%
\SNIP{Hybrids-Paper-Statements:thm:rim-s-idRefl+1-0}{%
\isakeywordONE{thm}\isamarkupfalse%
\ rim{\isacharunderscore}{\kern0pt}s{\isacharunderscore}{\kern0pt}idRefl%
\isanewline%
}%
\SNIP{Hybrids-Paper-Statements:thm:rim-s-idRefl+1-1}{%
\isa{{\isasymlbrakk}\isaconst{rim{\isacharunderscore}{\kern0pt}host}\ \isavar{W}\ \isavar{HS}\ \isavar{ent}\ \isavar{adm}\ \isavar{imp}{\isacharsemicolon}{\kern0pt}\ \isaconst{rim{\isacharunderscore}{\kern0pt}host{\isachardot}{\kern0pt}rim{\isacharunderscore}{\kern0pt}sE}\ \isavar{ent}\ \isavar{adm}\ \isavar{imp}\ \isavar{{\isasymDelta}}\ \isavar{w}\ {\isacharparenleft}{\kern0pt}\isaconst{gmsId}\ \isavar{X}\ \isavar{x}\ \isavar{y}{\isacharparenright}{\kern0pt}{\isacharsemicolon}{\kern0pt}\ \isaconst{rim{\isacharunderscore}{\kern0pt}host{\isachardot}{\kern0pt}rim{\isacharunderscore}{\kern0pt}sT}\ \isavar{ent}\ \isavar{adm}\ \isavar{imp}\ \isavar{{\isasymDelta}}\ \isavar{X}{\isasymrbrakk}\ {\isasymLongrightarrow}\ \isaconst{rim{\isacharunderscore}{\kern0pt}host{\isachardot}{\kern0pt}rim{\isacharunderscore}{\kern0pt}sEE}\ \isavar{ent}\ \isavar{adm}\ \isavar{imp}\ \isavar{{\isasymDelta}}\ \isavar{x}\ \isavar{y}\ \isavar{X}}%
}%
\SNIP{Hybrids-Paper-Statements:thm:rim-s-lamEq+1-0}{%
\isakeywordONE{thm}\isamarkupfalse%
\ rim{\isacharunderscore}{\kern0pt}s{\isacharunderscore}{\kern0pt}lamEq%
\isanewline%
}%
\SNIP{Hybrids-Paper-Statements:thm:rim-s-lamEq+1-1}{%
\isa{{\isasymlbrakk}\isaconst{rim{\isacharunderscore}{\kern0pt}host}\ \isavar{W}\ \isavar{HS}\ \isavar{ent}\ \isavar{adm}\ \isavar{imp}{\isacharsemicolon}{\kern0pt}\ \isaconst{rim{\isacharunderscore}{\kern0pt}host{\isachardot}{\kern0pt}rim{\isacharunderscore}{\kern0pt}sEE}\ \isavar{ent}\ \isavar{adm}\ \isavar{imp}\ {\isacharparenleft}{\kern0pt}\isavar{X}\ {\isacharhash}{\kern0pt}\ \isavar{{\isasymDelta}}{\isacharparenright}{\kern0pt}\ \isavar{y}\ \isavar{y{\isacharprime}{\kern0pt}}\ \isavar{Y}{\isacharsemicolon}{\kern0pt}\ \isaconst{rim{\isacharunderscore}{\kern0pt}host{\isachardot}{\kern0pt}rim{\isacharunderscore}{\kern0pt}sT}\ \isavar{ent}\ \isavar{adm}\ \isavar{imp}\ \isavar{{\isasymDelta}}\ {\isacharparenleft}{\kern0pt}\isaconst{gmsPi}\ \isavar{X}\ \isavar{Y}{\isacharparenright}{\kern0pt}{\isasymrbrakk}\ {\isasymLongrightarrow}\ \isaconst{rim{\isacharunderscore}{\kern0pt}host{\isachardot}{\kern0pt}rim{\isacharunderscore}{\kern0pt}sEE}\ \isavar{ent}\ \isavar{adm}\ \isavar{imp}\ \isavar{{\isasymDelta}}\ {\isacharparenleft}{\kern0pt}\isaconst{gmsLam}\ \isavar{y}{\isacharparenright}{\kern0pt}\ {\isacharparenleft}{\kern0pt}\isaconst{gmsLam}\ \isavar{y{\isacharprime}{\kern0pt}}{\isacharparenright}{\kern0pt}\ {\isacharparenleft}{\kern0pt}\isaconst{gmsPi}\ \isavar{X}\ \isavar{Y}{\isacharparenright}{\kern0pt}}%
}%
\SNIP{Hybrids-Paper-Statements:thm:rim-s-lamI+1-0}{%
\isakeywordONE{thm}\isamarkupfalse%
\ rim{\isacharunderscore}{\kern0pt}s{\isacharunderscore}{\kern0pt}lamI%
\isanewline%
}%
\SNIP{Hybrids-Paper-Statements:thm:rim-s-lamI+1-1}{%
\isa{{\isasymlbrakk}\isaconst{rim{\isacharunderscore}{\kern0pt}host}\ \isavar{W}\ \isavar{HS}\ \isavar{ent}\ \isavar{adm}\ \isavar{imp}{\isacharsemicolon}{\kern0pt}\ \isaconst{rim{\isacharunderscore}{\kern0pt}host{\isachardot}{\kern0pt}rim{\isacharunderscore}{\kern0pt}sE}\ \isavar{ent}\ \isavar{adm}\ \isavar{imp}\ {\isacharparenleft}{\kern0pt}\isavar{X}\ {\isacharhash}{\kern0pt}\ \isavar{{\isasymDelta}}{\isacharparenright}{\kern0pt}\ \isavar{y}\ \isavar{Y}{\isacharsemicolon}{\kern0pt}\ \isaconst{rim{\isacharunderscore}{\kern0pt}host{\isachardot}{\kern0pt}rim{\isacharunderscore}{\kern0pt}sT}\ \isavar{ent}\ \isavar{adm}\ \isavar{imp}\ \isavar{{\isasymDelta}}\ {\isacharparenleft}{\kern0pt}\isaconst{gmsPi}\ \isavar{X}\ \isavar{Y}{\isacharparenright}{\kern0pt}{\isasymrbrakk}\ {\isasymLongrightarrow}\ \isaconst{rim{\isacharunderscore}{\kern0pt}host{\isachardot}{\kern0pt}rim{\isacharunderscore}{\kern0pt}sE}\ \isavar{ent}\ \isavar{adm}\ \isavar{imp}\ \isavar{{\isasymDelta}}\ {\isacharparenleft}{\kern0pt}\isaconst{gmsLam}\ \isavar{y}{\isacharparenright}{\kern0pt}\ {\isacharparenleft}{\kern0pt}\isaconst{gmsPi}\ \isavar{X}\ \isavar{Y}{\isacharparenright}{\kern0pt}}%
}%
\SNIP{Hybrids-Paper-Statements:thm:rim-s-natF+1-0}{%
\isakeywordONE{thm}\isamarkupfalse%
\ rim{\isacharunderscore}{\kern0pt}s{\isacharunderscore}{\kern0pt}natF%
\isanewline%
}%
\SNIP{Hybrids-Paper-Statements:thm:rim-s-natF+1-1}{%
\isa{{\isasymlbrakk}\isaconst{rim{\isacharunderscore}{\kern0pt}host}\ \isavar{W}\ \isavar{HS}\ \isavar{ent}\ \isavar{adm}\ \isavar{imp}{\isacharsemicolon}{\kern0pt}\ \isaconst{rim{\isacharunderscore}{\kern0pt}host{\isachardot}{\kern0pt}rim{\isacharunderscore}{\kern0pt}sC}\ \isavar{ent}\ \isavar{adm}\ \isavar{imp}\ \isavar{{\isasymDelta}}{\isasymrbrakk}\ {\isasymLongrightarrow}\ \isaconst{rim{\isacharunderscore}{\kern0pt}host{\isachardot}{\kern0pt}rim{\isacharunderscore}{\kern0pt}sT}\ \isavar{ent}\ \isavar{adm}\ \isavar{imp}\ \isavar{{\isasymDelta}}\ \isaconst{gmsNat}}%
}%
\SNIP{Hybrids-Paper-Statements:thm:rim-s-piEq+1-0}{%
\isakeywordONE{thm}\isamarkupfalse%
\ rim{\isacharunderscore}{\kern0pt}s{\isacharunderscore}{\kern0pt}piEq%
\isanewline%
}%
\SNIP{Hybrids-Paper-Statements:thm:rim-s-piEq+1-1}{%
\isa{{\isasymlbrakk}\isaconst{rim{\isacharunderscore}{\kern0pt}host}\ \isavar{W}\ \isavar{HS}\ \isavar{ent}\ \isavar{adm}\ \isavar{imp}{\isacharsemicolon}{\kern0pt}\ \isavar{adm}\ \isavar{X}{\isacharsemicolon}{\kern0pt}\ \isavar{adm}\ \isavar{X{\isacharprime}{\kern0pt}}{\isacharsemicolon}{\kern0pt}\ \isaconst{rim{\isacharunderscore}{\kern0pt}host{\isachardot}{\kern0pt}rim{\isacharunderscore}{\kern0pt}sTE}\ \isavar{ent}\ \isavar{adm}\ \isavar{imp}\ \isavar{{\isasymDelta}}\ \isavar{X}\ \isavar{X{\isacharprime}{\kern0pt}}{\isacharsemicolon}{\kern0pt}\ \isaconst{rim{\isacharunderscore}{\kern0pt}host{\isachardot}{\kern0pt}rim{\isacharunderscore}{\kern0pt}sTE}\ \isavar{ent}\ \isavar{adm}\ \isavar{imp}\ {\isacharparenleft}{\kern0pt}\isavar{X}\ {\isacharhash}{\kern0pt}\ \isavar{{\isasymDelta}}{\isacharparenright}{\kern0pt}\ \isavar{Y}\ \isavar{Y{\isacharprime}{\kern0pt}}{\isasymrbrakk}\ {\isasymLongrightarrow}\ \isaconst{rim{\isacharunderscore}{\kern0pt}host{\isachardot}{\kern0pt}rim{\isacharunderscore}{\kern0pt}sTE}\ \isavar{ent}\ \isavar{adm}\ \isavar{imp}\ \isavar{{\isasymDelta}}\ {\isacharparenleft}{\kern0pt}\isaconst{gmsPi}\ \isavar{X}\ \isavar{Y}{\isacharparenright}{\kern0pt}\ {\isacharparenleft}{\kern0pt}\isaconst{gmsPi}\ \isavar{X{\isacharprime}{\kern0pt}}\ \isavar{Y{\isacharprime}{\kern0pt}}{\isacharparenright}{\kern0pt}}%
}%
\SNIP{Hybrids-Paper-Statements:thm:rim-s-piF+1-0}{%
\isakeywordONE{thm}\isamarkupfalse%
\ rim{\isacharunderscore}{\kern0pt}s{\isacharunderscore}{\kern0pt}piF%
\isanewline%
}%
\SNIP{Hybrids-Paper-Statements:thm:rim-s-piF+1-1}{%
\isa{{\isasymlbrakk}\isaconst{rim{\isacharunderscore}{\kern0pt}host}\ \isavar{W}\ \isavar{HS}\ \isavar{ent}\ \isavar{adm}\ \isavar{imp}{\isacharsemicolon}{\kern0pt}\ \isavar{adm}\ \isavar{X}{\isacharsemicolon}{\kern0pt}\ \isaconst{rim{\isacharunderscore}{\kern0pt}host{\isachardot}{\kern0pt}rim{\isacharunderscore}{\kern0pt}sT}\ \isavar{ent}\ \isavar{adm}\ \isavar{imp}\ \isavar{{\isasymDelta}}\ \isavar{X}{\isacharsemicolon}{\kern0pt}\ \isaconst{rim{\isacharunderscore}{\kern0pt}host{\isachardot}{\kern0pt}rim{\isacharunderscore}{\kern0pt}sT}\ \isavar{ent}\ \isavar{adm}\ \isavar{imp}\ {\isacharparenleft}{\kern0pt}\isavar{X}\ {\isacharhash}{\kern0pt}\ \isavar{{\isasymDelta}}{\isacharparenright}{\kern0pt}\ \isavar{Y}{\isasymrbrakk}\ {\isasymLongrightarrow}\ \isaconst{rim{\isacharunderscore}{\kern0pt}host{\isachardot}{\kern0pt}rim{\isacharunderscore}{\kern0pt}sT}\ \isavar{ent}\ \isavar{adm}\ \isavar{imp}\ \isavar{{\isasymDelta}}\ {\isacharparenleft}{\kern0pt}\isaconst{gmsPi}\ \isavar{X}\ \isavar{Y}{\isacharparenright}{\kern0pt}}%
}%
\SNIP{Hybrids-Paper-Statements:thm:rim-s-recBeta0+1-0}{%
\isakeywordONE{thm}\isamarkupfalse%
\ rim{\isacharunderscore}{\kern0pt}s{\isacharunderscore}{\kern0pt}recBeta{\isadigit{0}}%
\isanewline%
}%
\SNIP{Hybrids-Paper-Statements:thm:rim-s-recBeta0+1-1}{%
\isa{{\isasymlbrakk}\isaconst{rim{\isacharunderscore}{\kern0pt}host}\ \isavar{W}\ \isavar{HS}\ \isavar{ent}\ \isavar{adm}\ \isavar{imp}{\isacharsemicolon}{\kern0pt}\ \isaconst{rim{\isacharunderscore}{\kern0pt}host{\isachardot}{\kern0pt}rim{\isacharunderscore}{\kern0pt}sE}\ \isavar{ent}\ \isavar{adm}\ \isavar{imp}\ \isavar{{\isasymDelta}}\ \isavar{y}\ {\isacharparenleft}{\kern0pt}\isaconst{gms{\isacharunderscore}{\kern0pt}subT}\ {\isacharparenleft}{\kern0pt}\isaconst{case{\isacharunderscore}{\kern0pt}nat}\ \isaconst{gmsZero}\ \isaconst{gmsV}{\isacharparenright}{\kern0pt}\ \isavar{Zm}{\isacharparenright}{\kern0pt}{\isacharsemicolon}{\kern0pt}\ \isaconst{rim{\isacharunderscore}{\kern0pt}host{\isachardot}{\kern0pt}rim{\isacharunderscore}{\kern0pt}sE}\ \isavar{ent}\ \isavar{adm}\ \isavar{imp}\ {\isacharparenleft}{\kern0pt}\isavar{Zm}\ {\isacharhash}{\kern0pt}\ \isaconst{gmsNat}\ {\isacharhash}{\kern0pt}\ \isavar{{\isasymDelta}}{\isacharparenright}{\kern0pt}\ \isavar{z}\ {\isacharparenleft}{\kern0pt}\isaconst{gms{\isacharunderscore}{\kern0pt}subT}\ {\isacharparenleft}{\kern0pt}\isaconst{case{\isacharunderscore}{\kern0pt}nat}\ {\isacharparenleft}{\kern0pt}\isaconst{gmsSuc}\ {\isacharparenleft}{\kern0pt}\isaconst{gmsV}\ {\isacharparenleft}{\kern0pt}\isaconst{Suc}\ {\isadigit{0}}{\isacharparenright}{\kern0pt}{\isacharparenright}{\kern0pt}{\isacharparenright}{\kern0pt}\ {\isacharparenleft}{\kern0pt}{\isasymlambda}\isabound{i}{\isachardot}{\kern0pt}\ \isaconst{gmsV}\ {\isacharparenleft}{\kern0pt}\isaconst{Suc}\ {\isacharparenleft}{\kern0pt}\isaconst{Suc}\ \isabound{i}{\isacharparenright}{\kern0pt}{\isacharparenright}{\kern0pt}{\isacharparenright}{\kern0pt}{\isacharparenright}{\kern0pt}\ \isavar{Zm}{\isacharparenright}{\kern0pt}{\isacharsemicolon}{\kern0pt}\ \isaconst{rim{\isacharunderscore}{\kern0pt}host{\isachardot}{\kern0pt}rim{\isacharunderscore}{\kern0pt}sT}\ \isavar{ent}\ \isavar{adm}\ \isavar{imp}\ \isavar{{\isasymDelta}}\ {\isacharparenleft}{\kern0pt}\isaconst{gms{\isacharunderscore}{\kern0pt}subT}\ {\isacharparenleft}{\kern0pt}\isaconst{case{\isacharunderscore}{\kern0pt}nat}\ \isaconst{gmsZero}\ \isaconst{gmsV}{\isacharparenright}{\kern0pt}\ \isavar{Zm}{\isacharparenright}{\kern0pt}{\isasymrbrakk}\ {\isasymLongrightarrow}\ \isaconst{rim{\isacharunderscore}{\kern0pt}host{\isachardot}{\kern0pt}rim{\isacharunderscore}{\kern0pt}sEE}\ \isavar{ent}\ \isavar{adm}\ \isavar{imp}\ \isavar{{\isasymDelta}}\ {\isacharparenleft}{\kern0pt}\isaconst{gmsRec}\ \isaconst{gmsZero}\ \isavar{y}\ \isavar{z}{\isacharparenright}{\kern0pt}\ \isavar{y}\ {\isacharparenleft}{\kern0pt}\isaconst{gms{\isacharunderscore}{\kern0pt}subT}\ {\isacharparenleft}{\kern0pt}\isaconst{case{\isacharunderscore}{\kern0pt}nat}\ \isaconst{gmsZero}\ \isaconst{gmsV}{\isacharparenright}{\kern0pt}\ \isavar{Zm}{\isacharparenright}{\kern0pt}}%
}%
\SNIP{Hybrids-Paper-Statements:thm:rim-s-recBetaS+1-0}{%
\isakeywordONE{thm}\isamarkupfalse%
\ rim{\isacharunderscore}{\kern0pt}s{\isacharunderscore}{\kern0pt}recBetaS%
\isanewline%
}%
\SNIP{Hybrids-Paper-Statements:thm:rim-s-recBetaS+1-1}{%
\isa{{\isasymlbrakk}\isaconst{rim{\isacharunderscore}{\kern0pt}host}\ \isavar{W}\ \isavar{HS}\ \isavar{ent}\ \isavar{adm}\ \isavar{imp}{\isacharsemicolon}{\kern0pt}\ \isaconst{rim{\isacharunderscore}{\kern0pt}host{\isachardot}{\kern0pt}rim{\isacharunderscore}{\kern0pt}sE}\ \isavar{ent}\ \isavar{adm}\ \isavar{imp}\ \isavar{{\isasymDelta}}\ \isavar{x}\ \isaconst{gmsNat}{\isacharsemicolon}{\kern0pt}\ \isaconst{rim{\isacharunderscore}{\kern0pt}host{\isachardot}{\kern0pt}rim{\isacharunderscore}{\kern0pt}sE}\ \isavar{ent}\ \isavar{adm}\ \isavar{imp}\ \isavar{{\isasymDelta}}\ \isavar{y}\ {\isacharparenleft}{\kern0pt}\isaconst{gms{\isacharunderscore}{\kern0pt}subT}\ {\isacharparenleft}{\kern0pt}\isaconst{case{\isacharunderscore}{\kern0pt}nat}\ \isaconst{gmsZero}\ \isaconst{gmsV}{\isacharparenright}{\kern0pt}\ \isavar{Zm}{\isacharparenright}{\kern0pt}{\isacharsemicolon}{\kern0pt}\ \isaconst{rim{\isacharunderscore}{\kern0pt}host{\isachardot}{\kern0pt}rim{\isacharunderscore}{\kern0pt}sE}\ \isavar{ent}\ \isavar{adm}\ \isavar{imp}\ {\isacharparenleft}{\kern0pt}\isavar{Zm}\ {\isacharhash}{\kern0pt}\ \isaconst{gmsNat}\ {\isacharhash}{\kern0pt}\ \isavar{{\isasymDelta}}{\isacharparenright}{\kern0pt}\ \isavar{z}\ {\isacharparenleft}{\kern0pt}\isaconst{gms{\isacharunderscore}{\kern0pt}subT}\ {\isacharparenleft}{\kern0pt}\isaconst{case{\isacharunderscore}{\kern0pt}nat}\ {\isacharparenleft}{\kern0pt}\isaconst{gmsSuc}\ {\isacharparenleft}{\kern0pt}\isaconst{gmsV}\ {\isacharparenleft}{\kern0pt}\isaconst{Suc}\ {\isadigit{0}}{\isacharparenright}{\kern0pt}{\isacharparenright}{\kern0pt}{\isacharparenright}{\kern0pt}\ {\isacharparenleft}{\kern0pt}{\isasymlambda}\isabound{i}{\isachardot}{\kern0pt}\ \isaconst{gmsV}\ {\isacharparenleft}{\kern0pt}\isaconst{Suc}\ {\isacharparenleft}{\kern0pt}\isaconst{Suc}\ \isabound{i}{\isacharparenright}{\kern0pt}{\isacharparenright}{\kern0pt}{\isacharparenright}{\kern0pt}{\isacharparenright}{\kern0pt}\ \isavar{Zm}{\isacharparenright}{\kern0pt}{\isacharsemicolon}{\kern0pt}\ \isaconst{rim{\isacharunderscore}{\kern0pt}host{\isachardot}{\kern0pt}rim{\isacharunderscore}{\kern0pt}sT}\ \isavar{ent}\ \isavar{adm}\ \isavar{imp}\ \isavar{{\isasymDelta}}\ {\isacharparenleft}{\kern0pt}\isaconst{gms{\isacharunderscore}{\kern0pt}subT}\ {\isacharparenleft}{\kern0pt}\isaconst{case{\isacharunderscore}{\kern0pt}nat}\ {\isacharparenleft}{\kern0pt}\isaconst{gmsSuc}\ \isavar{x}{\isacharparenright}{\kern0pt}\ \isaconst{gmsV}{\isacharparenright}{\kern0pt}\ \isavar{Zm}{\isacharparenright}{\kern0pt}{\isasymrbrakk}\ {\isasymLongrightarrow}\ \isaconst{rim{\isacharunderscore}{\kern0pt}host{\isachardot}{\kern0pt}rim{\isacharunderscore}{\kern0pt}sEE}\ \isavar{ent}\ \isavar{adm}\ \isavar{imp}\ \isavar{{\isasymDelta}}\ {\isacharparenleft}{\kern0pt}\isaconst{gmsRec}\ {\isacharparenleft}{\kern0pt}\isaconst{gmsSuc}\ \isavar{x}{\isacharparenright}{\kern0pt}\ \isavar{y}\ \isavar{z}{\isacharparenright}{\kern0pt}\ {\isacharparenleft}{\kern0pt}\isaconst{gms{\isacharunderscore}{\kern0pt}subO}\ {\isacharparenleft}{\kern0pt}\isaconst{case{\isacharunderscore}{\kern0pt}nat}\ {\isacharparenleft}{\kern0pt}\isaconst{gmsRec}\ \isavar{x}\ \isavar{y}\ \isavar{z}{\isacharparenright}{\kern0pt}\ {\isacharparenleft}{\kern0pt}\isaconst{case{\isacharunderscore}{\kern0pt}nat}\ \isavar{x}\ \isaconst{gmsV}{\isacharparenright}{\kern0pt}{\isacharparenright}{\kern0pt}\ \isavar{z}{\isacharparenright}{\kern0pt}\ {\isacharparenleft}{\kern0pt}\isaconst{gms{\isacharunderscore}{\kern0pt}subT}\ {\isacharparenleft}{\kern0pt}\isaconst{case{\isacharunderscore}{\kern0pt}nat}\ {\isacharparenleft}{\kern0pt}\isaconst{gmsSuc}\ \isavar{x}{\isacharparenright}{\kern0pt}\ \isaconst{gmsV}{\isacharparenright}{\kern0pt}\ \isavar{Zm}{\isacharparenright}{\kern0pt}}%
}%
\SNIP{Hybrids-Paper-Statements:thm:rim-s-recE+1-0}{%
\isakeywordONE{thm}\isamarkupfalse%
\ rim{\isacharunderscore}{\kern0pt}s{\isacharunderscore}{\kern0pt}recE%
\isanewline%
}%
\SNIP{Hybrids-Paper-Statements:thm:rim-s-recE+1-1}{%
\isa{{\isasymlbrakk}\isaconst{rim{\isacharunderscore}{\kern0pt}host}\ \isavar{W}\ \isavar{HS}\ \isavar{ent}\ \isavar{adm}\ \isavar{imp}{\isacharsemicolon}{\kern0pt}\ \isaconst{rim{\isacharunderscore}{\kern0pt}host{\isachardot}{\kern0pt}rim{\isacharunderscore}{\kern0pt}sE}\ \isavar{ent}\ \isavar{adm}\ \isavar{imp}\ \isavar{{\isasymDelta}}\ \isavar{w}\ \isaconst{gmsNat}{\isacharsemicolon}{\kern0pt}\ \isaconst{rim{\isacharunderscore}{\kern0pt}host{\isachardot}{\kern0pt}rim{\isacharunderscore}{\kern0pt}sE}\ \isavar{ent}\ \isavar{adm}\ \isavar{imp}\ \isavar{{\isasymDelta}}\ \isavar{y}\ {\isacharparenleft}{\kern0pt}\isaconst{gms{\isacharunderscore}{\kern0pt}subT}\ {\isacharparenleft}{\kern0pt}\isaconst{case{\isacharunderscore}{\kern0pt}nat}\ \isaconst{gmsZero}\ \isaconst{gmsV}{\isacharparenright}{\kern0pt}\ \isavar{Zm}{\isacharparenright}{\kern0pt}{\isacharsemicolon}{\kern0pt}\ \isaconst{rim{\isacharunderscore}{\kern0pt}host{\isachardot}{\kern0pt}rim{\isacharunderscore}{\kern0pt}sE}\ \isavar{ent}\ \isavar{adm}\ \isavar{imp}\ {\isacharparenleft}{\kern0pt}\isavar{Zm}\ {\isacharhash}{\kern0pt}\ \isaconst{gmsNat}\ {\isacharhash}{\kern0pt}\ \isavar{{\isasymDelta}}{\isacharparenright}{\kern0pt}\ \isavar{z}\ {\isacharparenleft}{\kern0pt}\isaconst{gms{\isacharunderscore}{\kern0pt}subT}\ {\isacharparenleft}{\kern0pt}\isaconst{case{\isacharunderscore}{\kern0pt}nat}\ {\isacharparenleft}{\kern0pt}\isaconst{gmsSuc}\ {\isacharparenleft}{\kern0pt}\isaconst{gmsV}\ {\isacharparenleft}{\kern0pt}\isaconst{Suc}\ {\isadigit{0}}{\isacharparenright}{\kern0pt}{\isacharparenright}{\kern0pt}{\isacharparenright}{\kern0pt}\ {\isacharparenleft}{\kern0pt}{\isasymlambda}\isabound{i}{\isachardot}{\kern0pt}\ \isaconst{gmsV}\ {\isacharparenleft}{\kern0pt}\isaconst{Suc}\ {\isacharparenleft}{\kern0pt}\isaconst{Suc}\ \isabound{i}{\isacharparenright}{\kern0pt}{\isacharparenright}{\kern0pt}{\isacharparenright}{\kern0pt}{\isacharparenright}{\kern0pt}\ \isavar{Zm}{\isacharparenright}{\kern0pt}{\isacharsemicolon}{\kern0pt}\ \isaconst{rim{\isacharunderscore}{\kern0pt}host{\isachardot}{\kern0pt}rim{\isacharunderscore}{\kern0pt}sT}\ \isavar{ent}\ \isavar{adm}\ \isavar{imp}\ \isavar{{\isasymDelta}}\ {\isacharparenleft}{\kern0pt}\isaconst{gms{\isacharunderscore}{\kern0pt}subT}\ {\isacharparenleft}{\kern0pt}\isaconst{case{\isacharunderscore}{\kern0pt}nat}\ \isavar{w}\ \isaconst{gmsV}{\isacharparenright}{\kern0pt}\ \isavar{Zm}{\isacharparenright}{\kern0pt}{\isasymrbrakk}\ {\isasymLongrightarrow}\ \isaconst{rim{\isacharunderscore}{\kern0pt}host{\isachardot}{\kern0pt}rim{\isacharunderscore}{\kern0pt}sE}\ \isavar{ent}\ \isavar{adm}\ \isavar{imp}\ \isavar{{\isasymDelta}}\ {\isacharparenleft}{\kern0pt}\isaconst{gmsRec}\ \isavar{w}\ \isavar{y}\ \isavar{z}{\isacharparenright}{\kern0pt}\ {\isacharparenleft}{\kern0pt}\isaconst{gms{\isacharunderscore}{\kern0pt}subT}\ {\isacharparenleft}{\kern0pt}\isaconst{case{\isacharunderscore}{\kern0pt}nat}\ \isavar{w}\ \isaconst{gmsV}{\isacharparenright}{\kern0pt}\ \isavar{Zm}{\isacharparenright}{\kern0pt}}%
}%
\SNIP{Hybrids-Paper-Statements:thm:rim-s-recEq+1-0}{%
\isakeywordONE{thm}\isamarkupfalse%
\ rim{\isacharunderscore}{\kern0pt}s{\isacharunderscore}{\kern0pt}recEq%
\isanewline%
}%
\SNIP{Hybrids-Paper-Statements:thm:rim-s-recEq+1-1}{%
\isa{{\isasymlbrakk}\isaconst{rim{\isacharunderscore}{\kern0pt}host}\ \isavar{W}\ \isavar{HS}\ \isavar{ent}\ \isavar{adm}\ \isavar{imp}{\isacharsemicolon}{\kern0pt}\ \isaconst{rim{\isacharunderscore}{\kern0pt}host{\isachardot}{\kern0pt}rim{\isacharunderscore}{\kern0pt}sEE}\ \isavar{ent}\ \isavar{adm}\ \isavar{imp}\ \isavar{{\isasymDelta}}\ \isavar{w}\ \isavar{w{\isacharprime}{\kern0pt}}\ \isaconst{gmsNat}{\isacharsemicolon}{\kern0pt}\ \isaconst{rim{\isacharunderscore}{\kern0pt}host{\isachardot}{\kern0pt}rim{\isacharunderscore}{\kern0pt}sEE}\ \isavar{ent}\ \isavar{adm}\ \isavar{imp}\ \isavar{{\isasymDelta}}\ \isavar{y}\ \isavar{y{\isacharprime}{\kern0pt}}\ {\isacharparenleft}{\kern0pt}\isaconst{gms{\isacharunderscore}{\kern0pt}subT}\ {\isacharparenleft}{\kern0pt}\isaconst{case{\isacharunderscore}{\kern0pt}nat}\ \isaconst{gmsZero}\ \isaconst{gmsV}{\isacharparenright}{\kern0pt}\ \isavar{Zm}{\isacharparenright}{\kern0pt}{\isacharsemicolon}{\kern0pt}\ \isaconst{rim{\isacharunderscore}{\kern0pt}host{\isachardot}{\kern0pt}rim{\isacharunderscore}{\kern0pt}sEE}\ \isavar{ent}\ \isavar{adm}\ \isavar{imp}\ {\isacharparenleft}{\kern0pt}\isavar{Zm}\ {\isacharhash}{\kern0pt}\ \isaconst{gmsNat}\ {\isacharhash}{\kern0pt}\ \isavar{{\isasymDelta}}{\isacharparenright}{\kern0pt}\ \isavar{z}\ \isavar{z{\isacharprime}{\kern0pt}}\ {\isacharparenleft}{\kern0pt}\isaconst{gms{\isacharunderscore}{\kern0pt}subT}\ {\isacharparenleft}{\kern0pt}\isaconst{case{\isacharunderscore}{\kern0pt}nat}\ {\isacharparenleft}{\kern0pt}\isaconst{gmsSuc}\ {\isacharparenleft}{\kern0pt}\isaconst{gmsV}\ {\isacharparenleft}{\kern0pt}\isaconst{Suc}\ {\isadigit{0}}{\isacharparenright}{\kern0pt}{\isacharparenright}{\kern0pt}{\isacharparenright}{\kern0pt}\ {\isacharparenleft}{\kern0pt}{\isasymlambda}\isabound{i}{\isachardot}{\kern0pt}\ \isaconst{gmsV}\ {\isacharparenleft}{\kern0pt}\isaconst{Suc}\ {\isacharparenleft}{\kern0pt}\isaconst{Suc}\ \isabound{i}{\isacharparenright}{\kern0pt}{\isacharparenright}{\kern0pt}{\isacharparenright}{\kern0pt}{\isacharparenright}{\kern0pt}\ \isavar{Zm}{\isacharparenright}{\kern0pt}{\isacharsemicolon}{\kern0pt}\ \isaconst{rim{\isacharunderscore}{\kern0pt}host{\isachardot}{\kern0pt}rim{\isacharunderscore}{\kern0pt}sT}\ \isavar{ent}\ \isavar{adm}\ \isavar{imp}\ \isavar{{\isasymDelta}}\ {\isacharparenleft}{\kern0pt}\isaconst{gms{\isacharunderscore}{\kern0pt}subT}\ {\isacharparenleft}{\kern0pt}\isaconst{case{\isacharunderscore}{\kern0pt}nat}\ \isavar{w}\ \isaconst{gmsV}{\isacharparenright}{\kern0pt}\ \isavar{Zm}{\isacharparenright}{\kern0pt}{\isasymrbrakk}\ {\isasymLongrightarrow}\ \isaconst{rim{\isacharunderscore}{\kern0pt}host{\isachardot}{\kern0pt}rim{\isacharunderscore}{\kern0pt}sEE}\ \isavar{ent}\ \isavar{adm}\ \isavar{imp}\ \isavar{{\isasymDelta}}\ {\isacharparenleft}{\kern0pt}\isaconst{gmsRec}\ \isavar{w}\ \isavar{y}\ \isavar{z}{\isacharparenright}{\kern0pt}\ {\isacharparenleft}{\kern0pt}\isaconst{gmsRec}\ \isavar{w{\isacharprime}{\kern0pt}}\ \isavar{y{\isacharprime}{\kern0pt}}\ \isavar{z{\isacharprime}{\kern0pt}}{\isacharparenright}{\kern0pt}\ {\isacharparenleft}{\kern0pt}\isaconst{gms{\isacharunderscore}{\kern0pt}subT}\ {\isacharparenleft}{\kern0pt}\isaconst{case{\isacharunderscore}{\kern0pt}nat}\ \isavar{w}\ \isaconst{gmsV}{\isacharparenright}{\kern0pt}\ \isavar{Zm}{\isacharparenright}{\kern0pt}}%
}%
\SNIP{Hybrids-Paper-Statements:thm:rim-s-reflI+1-0}{%
\isakeywordONE{thm}\isamarkupfalse%
\ rim{\isacharunderscore}{\kern0pt}s{\isacharunderscore}{\kern0pt}reflI%
\isanewline%
}%
\SNIP{Hybrids-Paper-Statements:thm:rim-s-reflI+1-1}{%
\isa{{\isasymlbrakk}\isaconst{rim{\isacharunderscore}{\kern0pt}host}\ \isavar{W}\ \isavar{HS}\ \isavar{ent}\ \isavar{adm}\ \isavar{imp}{\isacharsemicolon}{\kern0pt}\ \isaconst{rim{\isacharunderscore}{\kern0pt}host{\isachardot}{\kern0pt}rim{\isacharunderscore}{\kern0pt}sEE}\ \isavar{ent}\ \isavar{adm}\ \isavar{imp}\ \isavar{{\isasymDelta}}\ \isavar{x}\ \isavar{y}\ \isavar{X}{\isacharsemicolon}{\kern0pt}\ \isaconst{rim{\isacharunderscore}{\kern0pt}host{\isachardot}{\kern0pt}rim{\isacharunderscore}{\kern0pt}sT}\ \isavar{ent}\ \isavar{adm}\ \isavar{imp}\ \isavar{{\isasymDelta}}\ {\isacharparenleft}{\kern0pt}\isaconst{gmsId}\ \isavar{X}\ \isavar{x}\ \isavar{y}{\isacharparenright}{\kern0pt}{\isasymrbrakk}\ {\isasymLongrightarrow}\ \isaconst{rim{\isacharunderscore}{\kern0pt}host{\isachardot}{\kern0pt}rim{\isacharunderscore}{\kern0pt}sE}\ \isavar{ent}\ \isavar{adm}\ \isavar{imp}\ \isavar{{\isasymDelta}}\ \isaconst{gmsRefl}\ {\isacharparenleft}{\kern0pt}\isaconst{gmsId}\ \isavar{X}\ \isavar{x}\ \isavar{y}{\isacharparenright}{\kern0pt}}%
}%
\SNIP{Hybrids-Paper-Statements:thm:rim-s-subTy+1-0}{%
\isakeywordONE{thm}\isamarkupfalse%
\ rim{\isacharunderscore}{\kern0pt}s{\isacharunderscore}{\kern0pt}subTy%
\isanewline%
}%
\SNIP{Hybrids-Paper-Statements:thm:rim-s-subTy+1-1}{%
\isa{{\isasymlbrakk}\isaconst{rim{\isacharunderscore}{\kern0pt}host}\ \isavar{W}\ \isavar{HS}\ \isavar{ent}\ \isavar{adm}\ \isavar{imp}{\isacharsemicolon}{\kern0pt}\ \isaconst{rim{\isacharunderscore}{\kern0pt}host{\isachardot}{\kern0pt}rim{\isacharunderscore}{\kern0pt}sE}\ \isavar{ent}\ \isavar{adm}\ \isavar{imp}\ \isavar{{\isasymDelta}}\ \isavar{x}\ \isavar{X}{\isacharsemicolon}{\kern0pt}\ \isaconst{rim{\isacharunderscore}{\kern0pt}host{\isachardot}{\kern0pt}rim{\isacharunderscore}{\kern0pt}sT}\ \isavar{ent}\ \isavar{adm}\ \isavar{imp}\ {\isacharparenleft}{\kern0pt}\isavar{X}\ {\isacharhash}{\kern0pt}\ \isavar{{\isasymDelta}}{\isacharparenright}{\kern0pt}\ \isavar{Y}{\isasymrbrakk}\ {\isasymLongrightarrow}\ \isaconst{rim{\isacharunderscore}{\kern0pt}host{\isachardot}{\kern0pt}rim{\isacharunderscore}{\kern0pt}sT}\ \isavar{ent}\ \isavar{adm}\ \isavar{imp}\ \isavar{{\isasymDelta}}\ {\isacharparenleft}{\kern0pt}\isaconst{gms{\isacharunderscore}{\kern0pt}subT}\ {\isacharparenleft}{\kern0pt}\isaconst{case{\isacharunderscore}{\kern0pt}nat}\ \isavar{x}\ \isaconst{gmsV}{\isacharparenright}{\kern0pt}\ \isavar{Y}{\isacharparenright}{\kern0pt}}%
}%
\SNIP{Hybrids-Paper-Statements:thm:rim-s-subTyEq+1-0}{%
\isakeywordONE{thm}\isamarkupfalse%
\ rim{\isacharunderscore}{\kern0pt}s{\isacharunderscore}{\kern0pt}subTyEq%
\isanewline%
}%
\SNIP{Hybrids-Paper-Statements:thm:rim-s-subTyEq+1-1}{%
\isa{{\isasymlbrakk}\isaconst{rim{\isacharunderscore}{\kern0pt}host}\ \isavar{W}\ \isavar{HS}\ \isavar{ent}\ \isavar{adm}\ \isavar{imp}{\isacharsemicolon}{\kern0pt}\ \isaconst{rim{\isacharunderscore}{\kern0pt}host{\isachardot}{\kern0pt}rim{\isacharunderscore}{\kern0pt}sEE}\ \isavar{ent}\ \isavar{adm}\ \isavar{imp}\ \isavar{{\isasymDelta}}\ \isavar{x}\ \isavar{x{\isacharprime}{\kern0pt}}\ \isavar{X}{\isacharsemicolon}{\kern0pt}\ \isaconst{rim{\isacharunderscore}{\kern0pt}host{\isachardot}{\kern0pt}rim{\isacharunderscore}{\kern0pt}sTE}\ \isavar{ent}\ \isavar{adm}\ \isavar{imp}\ {\isacharparenleft}{\kern0pt}\isavar{X}\ {\isacharhash}{\kern0pt}\ \isavar{{\isasymDelta}}{\isacharparenright}{\kern0pt}\ \isavar{Y}\ \isavar{Y{\isacharprime}{\kern0pt}}{\isasymrbrakk}\ {\isasymLongrightarrow}\ \isaconst{rim{\isacharunderscore}{\kern0pt}host{\isachardot}{\kern0pt}rim{\isacharunderscore}{\kern0pt}sTE}\ \isavar{ent}\ \isavar{adm}\ \isavar{imp}\ \isavar{{\isasymDelta}}\ {\isacharparenleft}{\kern0pt}\isaconst{gms{\isacharunderscore}{\kern0pt}subT}\ {\isacharparenleft}{\kern0pt}\isaconst{case{\isacharunderscore}{\kern0pt}nat}\ \isavar{x}\ \isaconst{gmsV}{\isacharparenright}{\kern0pt}\ \isavar{Y}{\isacharparenright}{\kern0pt}\ {\isacharparenleft}{\kern0pt}\isaconst{gms{\isacharunderscore}{\kern0pt}subT}\ {\isacharparenleft}{\kern0pt}\isaconst{case{\isacharunderscore}{\kern0pt}nat}\ \isavar{x{\isacharprime}{\kern0pt}}\ \isaconst{gmsV}{\isacharparenright}{\kern0pt}\ \isavar{Y{\isacharprime}{\kern0pt}}{\isacharparenright}{\kern0pt}}%
}%
\SNIP{Hybrids-Paper-Statements:thm:rim-s-sucEq+1-0}{%
\isakeywordONE{thm}\isamarkupfalse%
\ rim{\isacharunderscore}{\kern0pt}s{\isacharunderscore}{\kern0pt}sucEq%
\isanewline%
}%
\SNIP{Hybrids-Paper-Statements:thm:rim-s-sucEq+1-1}{%
\isa{{\isasymlbrakk}\isaconst{rim{\isacharunderscore}{\kern0pt}host}\ \isavar{W}\ \isavar{HS}\ \isavar{ent}\ \isavar{adm}\ \isavar{imp}{\isacharsemicolon}{\kern0pt}\ \isaconst{rim{\isacharunderscore}{\kern0pt}host{\isachardot}{\kern0pt}rim{\isacharunderscore}{\kern0pt}sEE}\ \isavar{ent}\ \isavar{adm}\ \isavar{imp}\ \isavar{{\isasymDelta}}\ \isavar{x}\ \isavar{x{\isacharprime}{\kern0pt}}\ \isaconst{gmsNat}{\isacharsemicolon}{\kern0pt}\ \isaconst{rim{\isacharunderscore}{\kern0pt}host{\isachardot}{\kern0pt}rim{\isacharunderscore}{\kern0pt}sT}\ \isavar{ent}\ \isavar{adm}\ \isavar{imp}\ \isavar{{\isasymDelta}}\ \isaconst{gmsNat}{\isasymrbrakk}\ {\isasymLongrightarrow}\ \isaconst{rim{\isacharunderscore}{\kern0pt}host{\isachardot}{\kern0pt}rim{\isacharunderscore}{\kern0pt}sEE}\ \isavar{ent}\ \isavar{adm}\ \isavar{imp}\ \isavar{{\isasymDelta}}\ {\isacharparenleft}{\kern0pt}\isaconst{gmsSuc}\ \isavar{x}{\isacharparenright}{\kern0pt}\ {\isacharparenleft}{\kern0pt}\isaconst{gmsSuc}\ \isavar{x{\isacharprime}{\kern0pt}}{\isacharparenright}{\kern0pt}\ \isaconst{gmsNat}}%
}%
\SNIP{Hybrids-Paper-Statements:thm:rim-s-sucI+1-0}{%
\isakeywordONE{thm}\isamarkupfalse%
\ rim{\isacharunderscore}{\kern0pt}s{\isacharunderscore}{\kern0pt}sucI%
\isanewline%
}%
\SNIP{Hybrids-Paper-Statements:thm:rim-s-sucI+1-1}{%
\isa{{\isasymlbrakk}\isaconst{rim{\isacharunderscore}{\kern0pt}host}\ \isavar{W}\ \isavar{HS}\ \isavar{ent}\ \isavar{adm}\ \isavar{imp}{\isacharsemicolon}{\kern0pt}\ \isaconst{rim{\isacharunderscore}{\kern0pt}host{\isachardot}{\kern0pt}rim{\isacharunderscore}{\kern0pt}sE}\ \isavar{ent}\ \isavar{adm}\ \isavar{imp}\ \isavar{{\isasymDelta}}\ \isavar{x}\ \isaconst{gmsNat}{\isacharsemicolon}{\kern0pt}\ \isaconst{rim{\isacharunderscore}{\kern0pt}host{\isachardot}{\kern0pt}rim{\isacharunderscore}{\kern0pt}sT}\ \isavar{ent}\ \isavar{adm}\ \isavar{imp}\ \isavar{{\isasymDelta}}\ \isaconst{gmsNat}{\isasymrbrakk}\ {\isasymLongrightarrow}\ \isaconst{rim{\isacharunderscore}{\kern0pt}host{\isachardot}{\kern0pt}rim{\isacharunderscore}{\kern0pt}sE}\ \isavar{ent}\ \isavar{adm}\ \isavar{imp}\ \isavar{{\isasymDelta}}\ {\isacharparenleft}{\kern0pt}\isaconst{gmsSuc}\ \isavar{x}{\isacharparenright}{\kern0pt}\ \isaconst{gmsNat}}%
}%
\SNIP{Hybrids-Paper-Statements:thm:rim-s-tyRefl+1-0}{%
\isakeywordONE{thm}\isamarkupfalse%
\ rim{\isacharunderscore}{\kern0pt}s{\isacharunderscore}{\kern0pt}tyRefl%
\isanewline%
}%
\SNIP{Hybrids-Paper-Statements:thm:rim-s-tyRefl+1-1}{%
\isa{{\isasymlbrakk}\isaconst{rim{\isacharunderscore}{\kern0pt}host}\ \isavar{W}\ \isavar{HS}\ \isavar{ent}\ \isavar{adm}\ \isavar{imp}{\isacharsemicolon}{\kern0pt}\ \isaconst{rim{\isacharunderscore}{\kern0pt}host{\isachardot}{\kern0pt}rim{\isacharunderscore}{\kern0pt}sT}\ \isavar{ent}\ \isavar{adm}\ \isavar{imp}\ \isavar{{\isasymDelta}}\ \isavar{X}{\isasymrbrakk}\ {\isasymLongrightarrow}\ \isaconst{rim{\isacharunderscore}{\kern0pt}host{\isachardot}{\kern0pt}rim{\isacharunderscore}{\kern0pt}sTE}\ \isavar{ent}\ \isavar{adm}\ \isavar{imp}\ \isavar{{\isasymDelta}}\ \isavar{X}\ \isavar{X}}%
}%
\SNIP{Hybrids-Paper-Statements:thm:rim-s-uip+1-0}{%
\isakeywordONE{thm}\isamarkupfalse%
\ rim{\isacharunderscore}{\kern0pt}s{\isacharunderscore}{\kern0pt}uip%
\isanewline%
}%
\SNIP{Hybrids-Paper-Statements:thm:rim-s-uip+1-1}{%
\isa{{\isasymlbrakk}\isaconst{rim{\isacharunderscore}{\kern0pt}host}\ \isavar{W}\ \isavar{HS}\ \isavar{ent}\ \isavar{adm}\ \isavar{imp}{\isacharsemicolon}{\kern0pt}\ \isaconst{rim{\isacharunderscore}{\kern0pt}host{\isachardot}{\kern0pt}rim{\isacharunderscore}{\kern0pt}sE}\ \isavar{ent}\ \isavar{adm}\ \isavar{imp}\ \isavar{{\isasymDelta}}\ \isavar{w}\ {\isacharparenleft}{\kern0pt}\isaconst{gmsId}\ \isavar{X}\ \isavar{x}\ \isavar{y}{\isacharparenright}{\kern0pt}{\isacharsemicolon}{\kern0pt}\ \isaconst{rim{\isacharunderscore}{\kern0pt}host{\isachardot}{\kern0pt}rim{\isacharunderscore}{\kern0pt}sT}\ \isavar{ent}\ \isavar{adm}\ \isavar{imp}\ \isavar{{\isasymDelta}}\ \isavar{X}{\isacharsemicolon}{\kern0pt}\ \isaconst{rim{\isacharunderscore}{\kern0pt}host{\isachardot}{\kern0pt}rim{\isacharunderscore}{\kern0pt}sE}\ \isavar{ent}\ \isavar{adm}\ \isavar{imp}\ \isavar{{\isasymDelta}}\ \isavar{x}\ \isavar{X}{\isacharsemicolon}{\kern0pt}\ \isaconst{rim{\isacharunderscore}{\kern0pt}host{\isachardot}{\kern0pt}rim{\isacharunderscore}{\kern0pt}sE}\ \isavar{ent}\ \isavar{adm}\ \isavar{imp}\ \isavar{{\isasymDelta}}\ \isavar{y}\ \isavar{X}{\isasymrbrakk}\ {\isasymLongrightarrow}\ \isaconst{rim{\isacharunderscore}{\kern0pt}host{\isachardot}{\kern0pt}rim{\isacharunderscore}{\kern0pt}sEE}\ \isavar{ent}\ \isavar{adm}\ \isavar{imp}\ \isavar{{\isasymDelta}}\ \isavar{w}\ \isaconst{gmsRefl}\ {\isacharparenleft}{\kern0pt}\isaconst{gmsId}\ \isavar{X}\ \isavar{x}\ \isavar{y}{\isacharparenright}{\kern0pt}}%
}%
\SNIP{Hybrids-Paper-Statements:thm:rim-s-var+1-0}{%
\isakeywordONE{thm}\isamarkupfalse%
\ rim{\isacharunderscore}{\kern0pt}s{\isacharunderscore}{\kern0pt}var%
\isanewline%
}%
\SNIP{Hybrids-Paper-Statements:thm:rim-s-var+1-1}{%
\isa{{\isasymlbrakk}\isaconst{rim{\isacharunderscore}{\kern0pt}host}\ \isavar{W}\ \isavar{HS}\ \isavar{ent}\ \isavar{adm}\ \isavar{imp}{\isacharsemicolon}{\kern0pt}\ \isaconst{rim{\isacharunderscore}{\kern0pt}host{\isachardot}{\kern0pt}rim{\isacharunderscore}{\kern0pt}sC}\ \isavar{ent}\ \isavar{adm}\ \isavar{imp}\ \isavar{{\isasymDelta}}{\isacharsemicolon}{\kern0pt}\ \isaconst{rim{\isacharunderscore}{\kern0pt}host{\isachardot}{\kern0pt}rim{\isacharunderscore}{\kern0pt}sT}\ \isavar{ent}\ \isavar{adm}\ \isavar{imp}\ \isavar{{\isasymDelta}}\ \isavar{X}{\isasymrbrakk}\ {\isasymLongrightarrow}\ \isaconst{rim{\isacharunderscore}{\kern0pt}host{\isachardot}{\kern0pt}rim{\isacharunderscore}{\kern0pt}sE}\ \isavar{ent}\ \isavar{adm}\ \isavar{imp}\ {\isacharparenleft}{\kern0pt}\isavar{X}\ {\isacharhash}{\kern0pt}\ \isavar{{\isasymDelta}}{\isacharparenright}{\kern0pt}\ {\isacharparenleft}{\kern0pt}\isaconst{gmsV}\ {\isadigit{0}}{\isacharparenright}{\kern0pt}\ {\isacharparenleft}{\kern0pt}\isaconst{gms{\isacharunderscore}{\kern0pt}subT}\ {\isacharparenleft}{\kern0pt}{\isasymlambda}\isabound{j}{\isachardot}{\kern0pt}\ \isaconst{gmsV}\ {\isacharparenleft}{\kern0pt}\isaconst{Suc}\ \isabound{j}{\isacharparenright}{\kern0pt}{\isacharparenright}{\kern0pt}\ \isavar{X}{\isacharparenright}{\kern0pt}}%
}%
\SNIP{Hybrids-Paper-Statements:thm:rim-s-wkE+1-0}{%
\isakeywordONE{thm}\isamarkupfalse%
\ rim{\isacharunderscore}{\kern0pt}s{\isacharunderscore}{\kern0pt}wkE%
\isanewline%
}%
\SNIP{Hybrids-Paper-Statements:thm:rim-s-wkE+1-1}{%
\isa{{\isasymlbrakk}\isaconst{rim{\isacharunderscore}{\kern0pt}host}\ \isavar{W}\ \isavar{HS}\ \isavar{ent}\ \isavar{adm}\ \isavar{imp}{\isacharsemicolon}{\kern0pt}\ \isaconst{rim{\isacharunderscore}{\kern0pt}host{\isachardot}{\kern0pt}rim{\isacharunderscore}{\kern0pt}sE}\ \isavar{ent}\ \isavar{adm}\ \isavar{imp}\ \isavar{{\isasymDelta}}\ \isavar{x}\ \isavar{X}{\isacharsemicolon}{\kern0pt}\ \isaconst{rim{\isacharunderscore}{\kern0pt}host{\isachardot}{\kern0pt}rim{\isacharunderscore}{\kern0pt}sT}\ \isavar{ent}\ \isavar{adm}\ \isavar{imp}\ \isavar{{\isasymDelta}}\ \isavar{Y}{\isasymrbrakk}\ {\isasymLongrightarrow}\ \isaconst{rim{\isacharunderscore}{\kern0pt}host{\isachardot}{\kern0pt}rim{\isacharunderscore}{\kern0pt}sE}\ \isavar{ent}\ \isavar{adm}\ \isavar{imp}\ {\isacharparenleft}{\kern0pt}\isavar{Y}\ {\isacharhash}{\kern0pt}\ \isavar{{\isasymDelta}}{\isacharparenright}{\kern0pt}\ {\isacharparenleft}{\kern0pt}\isaconst{gms{\isacharunderscore}{\kern0pt}subO}\ {\isacharparenleft}{\kern0pt}{\isasymlambda}\isabound{j}{\isachardot}{\kern0pt}\ \isaconst{gmsV}\ {\isacharparenleft}{\kern0pt}\isaconst{Suc}\ \isabound{j}{\isacharparenright}{\kern0pt}{\isacharparenright}{\kern0pt}\ \isavar{x}{\isacharparenright}{\kern0pt}\ {\isacharparenleft}{\kern0pt}\isaconst{gms{\isacharunderscore}{\kern0pt}subT}\ {\isacharparenleft}{\kern0pt}{\isasymlambda}\isabound{j}{\isachardot}{\kern0pt}\ \isaconst{gmsV}\ {\isacharparenleft}{\kern0pt}\isaconst{Suc}\ \isabound{j}{\isacharparenright}{\kern0pt}{\isacharparenright}{\kern0pt}\ \isavar{X}{\isacharparenright}{\kern0pt}}%
}%
\SNIP{Hybrids-Paper-Statements:thm:rim-s-wkEE+1-0}{%
\isakeywordONE{thm}\isamarkupfalse%
\ rim{\isacharunderscore}{\kern0pt}s{\isacharunderscore}{\kern0pt}wkEE%
\isanewline%
}%
\SNIP{Hybrids-Paper-Statements:thm:rim-s-wkEE+1-1}{%
\isa{{\isasymlbrakk}\isaconst{rim{\isacharunderscore}{\kern0pt}host}\ \isavar{W}\ \isavar{HS}\ \isavar{ent}\ \isavar{adm}\ \isavar{imp}{\isacharsemicolon}{\kern0pt}\ \isaconst{rim{\isacharunderscore}{\kern0pt}host{\isachardot}{\kern0pt}rim{\isacharunderscore}{\kern0pt}sEE}\ \isavar{ent}\ \isavar{adm}\ \isavar{imp}\ \isavar{{\isasymDelta}}\ \isavar{x}\ \isavar{y}\ \isavar{X}{\isacharsemicolon}{\kern0pt}\ \isaconst{rim{\isacharunderscore}{\kern0pt}host{\isachardot}{\kern0pt}rim{\isacharunderscore}{\kern0pt}sT}\ \isavar{ent}\ \isavar{adm}\ \isavar{imp}\ \isavar{{\isasymDelta}}\ \isavar{Y}{\isasymrbrakk}\ {\isasymLongrightarrow}\ \isaconst{rim{\isacharunderscore}{\kern0pt}host{\isachardot}{\kern0pt}rim{\isacharunderscore}{\kern0pt}sEE}\ \isavar{ent}\ \isavar{adm}\ \isavar{imp}\ {\isacharparenleft}{\kern0pt}\isavar{Y}\ {\isacharhash}{\kern0pt}\ \isavar{{\isasymDelta}}{\isacharparenright}{\kern0pt}\ {\isacharparenleft}{\kern0pt}\isaconst{gms{\isacharunderscore}{\kern0pt}subO}\ {\isacharparenleft}{\kern0pt}{\isasymlambda}\isabound{j}{\isachardot}{\kern0pt}\ \isaconst{gmsV}\ {\isacharparenleft}{\kern0pt}\isaconst{Suc}\ \isabound{j}{\isacharparenright}{\kern0pt}{\isacharparenright}{\kern0pt}\ \isavar{x}{\isacharparenright}{\kern0pt}\ {\isacharparenleft}{\kern0pt}\isaconst{gms{\isacharunderscore}{\kern0pt}subO}\ {\isacharparenleft}{\kern0pt}{\isasymlambda}\isabound{j}{\isachardot}{\kern0pt}\ \isaconst{gmsV}\ {\isacharparenleft}{\kern0pt}\isaconst{Suc}\ \isabound{j}{\isacharparenright}{\kern0pt}{\isacharparenright}{\kern0pt}\ \isavar{y}{\isacharparenright}{\kern0pt}\ {\isacharparenleft}{\kern0pt}\isaconst{gms{\isacharunderscore}{\kern0pt}subT}\ {\isacharparenleft}{\kern0pt}{\isasymlambda}\isabound{j}{\isachardot}{\kern0pt}\ \isaconst{gmsV}\ {\isacharparenleft}{\kern0pt}\isaconst{Suc}\ \isabound{j}{\isacharparenright}{\kern0pt}{\isacharparenright}{\kern0pt}\ \isavar{X}{\isacharparenright}{\kern0pt}}%
}%
\SNIP{Hybrids-Paper-Statements:thm:rim-s-wkTE+1-0}{%
\isakeywordONE{thm}\isamarkupfalse%
\ rim{\isacharunderscore}{\kern0pt}s{\isacharunderscore}{\kern0pt}wkTE%
\isanewline%
}%
\SNIP{Hybrids-Paper-Statements:thm:rim-s-wkTE+1-1}{%
\isa{{\isasymlbrakk}\isaconst{rim{\isacharunderscore}{\kern0pt}host}\ \isavar{W}\ \isavar{HS}\ \isavar{ent}\ \isavar{adm}\ \isavar{imp}{\isacharsemicolon}{\kern0pt}\ \isaconst{rim{\isacharunderscore}{\kern0pt}host{\isachardot}{\kern0pt}rim{\isacharunderscore}{\kern0pt}sTE}\ \isavar{ent}\ \isavar{adm}\ \isavar{imp}\ \isavar{{\isasymDelta}}\ \isavar{X}\ \isavar{X{\isacharprime}{\kern0pt}}{\isacharsemicolon}{\kern0pt}\ \isaconst{rim{\isacharunderscore}{\kern0pt}host{\isachardot}{\kern0pt}rim{\isacharunderscore}{\kern0pt}sT}\ \isavar{ent}\ \isavar{adm}\ \isavar{imp}\ \isavar{{\isasymDelta}}\ \isavar{Y}{\isasymrbrakk}\ {\isasymLongrightarrow}\ \isaconst{rim{\isacharunderscore}{\kern0pt}host{\isachardot}{\kern0pt}rim{\isacharunderscore}{\kern0pt}sTE}\ \isavar{ent}\ \isavar{adm}\ \isavar{imp}\ {\isacharparenleft}{\kern0pt}\isavar{Y}\ {\isacharhash}{\kern0pt}\ \isavar{{\isasymDelta}}{\isacharparenright}{\kern0pt}\ {\isacharparenleft}{\kern0pt}\isaconst{gms{\isacharunderscore}{\kern0pt}subT}\ {\isacharparenleft}{\kern0pt}{\isasymlambda}\isabound{j}{\isachardot}{\kern0pt}\ \isaconst{gmsV}\ {\isacharparenleft}{\kern0pt}\isaconst{Suc}\ \isabound{j}{\isacharparenright}{\kern0pt}{\isacharparenright}{\kern0pt}\ \isavar{X}{\isacharparenright}{\kern0pt}\ {\isacharparenleft}{\kern0pt}\isaconst{gms{\isacharunderscore}{\kern0pt}subT}\ {\isacharparenleft}{\kern0pt}{\isasymlambda}\isabound{j}{\isachardot}{\kern0pt}\ \isaconst{gmsV}\ {\isacharparenleft}{\kern0pt}\isaconst{Suc}\ \isabound{j}{\isacharparenright}{\kern0pt}{\isacharparenright}{\kern0pt}\ \isavar{X{\isacharprime}{\kern0pt}}{\isacharparenright}{\kern0pt}}%
}%
\SNIP{Hybrids-Paper-Statements:thm:rim-s-zeroI+1-0}{%
\isakeywordONE{thm}\isamarkupfalse%
\ rim{\isacharunderscore}{\kern0pt}s{\isacharunderscore}{\kern0pt}zeroI%
\isanewline%
}%
\SNIP{Hybrids-Paper-Statements:thm:rim-s-zeroI+1-1}{%
\isa{{\isasymlbrakk}\isaconst{rim{\isacharunderscore}{\kern0pt}host}\ \isavar{W}\ \isavar{HS}\ \isavar{ent}\ \isavar{adm}\ \isavar{imp}{\isacharsemicolon}{\kern0pt}\ \isaconst{rim{\isacharunderscore}{\kern0pt}host{\isachardot}{\kern0pt}rim{\isacharunderscore}{\kern0pt}sC}\ \isavar{ent}\ \isavar{adm}\ \isavar{imp}\ \isavar{{\isasymDelta}}{\isacharsemicolon}{\kern0pt}\ \isaconst{rim{\isacharunderscore}{\kern0pt}host{\isachardot}{\kern0pt}rim{\isacharunderscore}{\kern0pt}sT}\ \isavar{ent}\ \isavar{adm}\ \isavar{imp}\ \isavar{{\isasymDelta}}\ \isaconst{gmsNat}{\isasymrbrakk}\ {\isasymLongrightarrow}\ \isaconst{rim{\isacharunderscore}{\kern0pt}host{\isachardot}{\kern0pt}rim{\isacharunderscore}{\kern0pt}sE}\ \isavar{ent}\ \isavar{adm}\ \isavar{imp}\ \isavar{{\isasymDelta}}\ \isaconst{gmsZero}\ \isaconst{gmsNat}}%
}%
\SNIP{Hybrids-Paper-Statements:thm:rim-sat+1-0}{%
\isakeywordONE{thm}\isamarkupfalse%
\ rim{\isacharunderscore}{\kern0pt}sat%
\isanewline%
}%
\SNIP{Hybrids-Paper-Statements:thm:rim-sat+1-1}{%
\isa{{\isasymlbrakk}\isaconst{rim{\isacharunderscore}{\kern0pt}host}\ \isavar{W}\ \isavar{HS}\ \isavar{ent}\ \isavar{adm}\ \isavar{imp}{\isacharsemicolon}{\kern0pt}\ \isaconst{rim{\isacharunderscore}{\kern0pt}host{\isachardot}{\kern0pt}rim{\isacharunderscore}{\kern0pt}KT}\ \isavar{ent}\ \isavar{adm}\ \isavar{imp}\ \isavar{{\isasymDelta}}\ \isavar{X}{\isacharsemicolon}{\kern0pt}\ \isaconst{rim{\isacharunderscore}{\kern0pt}host{\isachardot}{\kern0pt}rim{\isacharunderscore}{\kern0pt}Rel}\ \isavar{ent}\ \isavar{imp}\ \isavar{{\isasymTheta}}\ \isavar{{\isasymDelta}}\ \isavar{{\isasymtau}}\ \isavar{{\isasymrho}}\ \isavar{{\isasymtau}}\ \isavar{{\isasymrho}}{\isacharsemicolon}{\kern0pt}\ \isavar{ent}\ \isavar{{\isasymTheta}}\ {\isacharparenleft}{\kern0pt}\isaconst{rga{\isachardot}{\kern0pt}dfJn}\ \isavar{y}\ \isavar{z}{\isacharparenright}{\kern0pt}{\isacharsemicolon}{\kern0pt}\ \isavar{ent}\ \isavar{{\isasymTheta}}\ {\isacharparenleft}{\kern0pt}\isaconst{rga{\isachardot}{\kern0pt}dfJn}\ \isavar{y{\isacharprime}{\kern0pt}}\ \isavar{z{\isacharprime}{\kern0pt}}{\isacharparenright}{\kern0pt}{\isacharsemicolon}{\kern0pt}\ \isavar{ent}\ \isavar{{\isasymTheta}}\ {\isacharparenleft}{\kern0pt}\isaconst{rim{\isacharunderscore}{\kern0pt}per}\ \isavar{imp}\ \isavar{X}\ \isavar{{\isasymtau}}\ \isavar{{\isasymrho}}\ \isavar{z}\ \isavar{z{\isacharprime}{\kern0pt}}{\isacharparenright}{\kern0pt}{\isacharsemicolon}{\kern0pt}\ \isavar{ent}\ \isavar{{\isasymTheta}}\ {\isacharparenleft}{\kern0pt}\isavar{y}\ \isactrlbold N{\isacharparenright}{\kern0pt}{\isacharsemicolon}{\kern0pt}\ \isavar{ent}\ \isavar{{\isasymTheta}}\ {\isacharparenleft}{\kern0pt}\isavar{y{\isacharprime}{\kern0pt}}\ \isactrlbold N{\isacharparenright}{\kern0pt}{\isacharsemicolon}{\kern0pt}\ \isavar{ent}\ \isavar{{\isasymTheta}}\ {\isacharparenleft}{\kern0pt}\isavar{z}\ \isactrlbold N{\isacharparenright}{\kern0pt}{\isacharsemicolon}{\kern0pt}\ \isavar{ent}\ \isavar{{\isasymTheta}}\ {\isacharparenleft}{\kern0pt}\isavar{z{\isacharprime}{\kern0pt}}\ \isactrlbold N{\isacharparenright}{\kern0pt}{\isasymrbrakk}\ {\isasymLongrightarrow}\ \isavar{ent}\ \isavar{{\isasymTheta}}\ {\isacharparenleft}{\kern0pt}\isaconst{rim{\isacharunderscore}{\kern0pt}per}\ \isavar{imp}\ \isavar{X}\ \isavar{{\isasymtau}}\ \isavar{{\isasymrho}}\ \isavar{y}\ \isavar{y{\isacharprime}{\kern0pt}}{\isacharparenright}{\kern0pt}}%
}%
\SNIP{Hybrids-Paper-Statements:thm:rim-sig-repair+1-0}{%
\isakeywordONE{thm}\isamarkupfalse%
\ rim{\isacharunderscore}{\kern0pt}sig{\isacharunderscore}{\kern0pt}repair%
\isanewline%
}%
\SNIP{Hybrids-Paper-Statements:thm:rim-sig-repair+1-1}{%
\isa{{\isasymlbrakk}\isaconst{rim{\isacharunderscore}{\kern0pt}host}\ \isavar{W}\ \isavar{HS}\ \isavar{ent}\ \isavar{adm}\ \isavar{imp}{\isacharsemicolon}{\kern0pt}\ \isaconst{rim{\isacharunderscore}{\kern0pt}host{\isachardot}{\kern0pt}rim{\isacharunderscore}{\kern0pt}KT}\ \isavar{ent}\ \isavar{adm}\ \isavar{imp}\ \isavar{{\isasymDelta}}\ \isavar{A}{\isacharsemicolon}{\kern0pt}\ \isaconst{rim{\isacharunderscore}{\kern0pt}host{\isachardot}{\kern0pt}rim{\isacharunderscore}{\kern0pt}KT}\ \isavar{ent}\ \isavar{adm}\ \isavar{imp}\ {\isacharparenleft}{\kern0pt}\isavar{A}\ {\isacharhash}{\kern0pt}\ \isavar{{\isasymDelta}}{\isacharparenright}{\kern0pt}\ \isavar{B}{\isacharsemicolon}{\kern0pt}\ \isaconst{rim{\isacharunderscore}{\kern0pt}host{\isachardot}{\kern0pt}rim{\isacharunderscore}{\kern0pt}Rel}\ \isavar{ent}\ \isavar{imp}\ \isavar{{\isasymTheta}}\ \isavar{{\isasymDelta}}\ \isavar{{\isasymtau}}\ \isavar{{\isasymrho}}\ \isavar{{\isasymtau}}\ \isavar{{\isasymrho}}{\isacharsemicolon}{\kern0pt}\ \isavar{ent}\ \isavar{{\isasymTheta}}\ {\isacharparenleft}{\kern0pt}\isaconst{rim{\isacharunderscore}{\kern0pt}per}\ \isavar{imp}\ {\isacharparenleft}{\kern0pt}\isaconst{gmsSig}\ \isavar{A}\ \isavar{B}{\isacharparenright}{\kern0pt}\ \isavar{{\isasymtau}}\ \isavar{{\isasymrho}}\ \isavar{w}\ \isavar{w{\isacharprime}{\kern0pt}}{\isacharparenright}{\kern0pt}{\isacharsemicolon}{\kern0pt}\ \isavar{ent}\ \isavar{{\isasymTheta}}\ {\isacharparenleft}{\kern0pt}\isavar{w}\ \isactrlbold N{\isacharparenright}{\kern0pt}{\isacharsemicolon}{\kern0pt}\ \isavar{ent}\ \isavar{{\isasymTheta}}\ {\isacharparenleft}{\kern0pt}\isavar{w{\isacharprime}{\kern0pt}}\ \isactrlbold N{\isacharparenright}{\kern0pt}{\isasymrbrakk}\ {\isasymLongrightarrow}\ \isavar{ent}\ \isavar{{\isasymTheta}}\ {\isacharparenleft}{\kern0pt}\isaconst{rim{\isacharunderscore}{\kern0pt}per}\ \isavar{imp}\ {\isacharparenleft}{\kern0pt}\isaconst{gmsSig}\ \isavar{A}\ \isavar{B}{\isacharparenright}{\kern0pt}\ \isavar{{\isasymtau}}\ \isavar{{\isasymrho}}\ {\isacharparenleft}{\kern0pt}\isaconst{rga{\isachardot}{\kern0pt}cmApp}\ {\isacharparenleft}{\kern0pt}\isaconst{rga{\isachardot}{\kern0pt}cmApp}\ \isaconst{rga{\isachardot}{\kern0pt}gmkPr}\ {\isacharparenleft}{\kern0pt}\isaconst{rga{\isachardot}{\kern0pt}dfP{\isadigit{0}}}\ \isavar{w}{\isacharparenright}{\kern0pt}{\isacharparenright}{\kern0pt}\ {\isacharparenleft}{\kern0pt}\isaconst{rga{\isachardot}{\kern0pt}dfP{\isadigit{1}}}\ \isavar{w}{\isacharparenright}{\kern0pt}{\isacharparenright}{\kern0pt}\ \isavar{w{\isacharprime}{\kern0pt}}{\isacharparenright}{\kern0pt}}%
}%
\SNIP{Hybrids-Paper-Statements:thm:rim-tgt-holds+1-0}{%
\isakeywordONE{thm}\isamarkupfalse%
\ rim{\isacharunderscore}{\kern0pt}tgt{\isacharunderscore}{\kern0pt}holds%
\isanewline%
}%
\SNIP{Hybrids-Paper-Statements:thm:rim-tgt-holds+1-1}{%
\isa{\isaconst{rim{\isacharunderscore}{\kern0pt}host}\ \isavar{W}\ \isavar{HS}\ \isavar{ent}\ \isavar{adm}\ \isavar{imp}\ {\isasymLongrightarrow}\ \isaconst{gms{\isacharunderscore}{\kern0pt}tgt}\ {\isacharparenleft}{\kern0pt}\isaconst{rim{\isacharunderscore}{\kern0pt}host{\isachardot}{\kern0pt}rim{\isacharunderscore}{\kern0pt}sC}\ \isavar{ent}\ \isavar{adm}\ \isavar{imp}{\isacharparenright}{\kern0pt}\ {\isacharparenleft}{\kern0pt}\isaconst{rim{\isacharunderscore}{\kern0pt}host{\isachardot}{\kern0pt}rim{\isacharunderscore}{\kern0pt}sT}\ \isavar{ent}\ \isavar{adm}\ \isavar{imp}{\isacharparenright}{\kern0pt}\ {\isacharparenleft}{\kern0pt}\isaconst{rim{\isacharunderscore}{\kern0pt}host{\isachardot}{\kern0pt}rim{\isacharunderscore}{\kern0pt}sTE}\ \isavar{ent}\ \isavar{adm}\ \isavar{imp}{\isacharparenright}{\kern0pt}\ {\isacharparenleft}{\kern0pt}\isaconst{rim{\isacharunderscore}{\kern0pt}host{\isachardot}{\kern0pt}rim{\isacharunderscore}{\kern0pt}sE}\ \isavar{ent}\ \isavar{adm}\ \isavar{imp}{\isacharparenright}{\kern0pt}\ {\isacharparenleft}{\kern0pt}\isaconst{rim{\isacharunderscore}{\kern0pt}host{\isachardot}{\kern0pt}rim{\isacharunderscore}{\kern0pt}sEE}\ \isavar{ent}\ \isavar{adm}\ \isavar{imp}{\isacharparenright}{\kern0pt}\ {\isacharparenleft}{\kern0pt}{\isacharhash}{\kern0pt}{\isacharparenright}{\kern0pt}\ {\isacharbrackleft}{\kern0pt}{\isacharbrackright}{\kern0pt}\ \isaconst{gms{\isacharunderscore}{\kern0pt}subT}\ \isaconst{gms{\isacharunderscore}{\kern0pt}subO}\ \isaconst{gmsV}}%
}%
\SNIP{Hybrids-Paper-Statements:thm:rim-val0-refl+1-0}{%
\isakeywordONE{thm}\isamarkupfalse%
\ rim{\isacharunderscore}{\kern0pt}val{\isadigit{0}}{\isacharunderscore}{\kern0pt}refl%
\isanewline%
}%
\SNIP{Hybrids-Paper-Statements:thm:rim-val0-refl+1-1}{%
\isa{\isaconst{rim{\isacharunderscore}{\kern0pt}host}\ \isavar{W}\ \isavar{HS}\ \isavar{ent}\ \isavar{adm}\ \isavar{imp}\ {\isasymLongrightarrow}\ \isavar{ent}\ \isavar{{\isasymTheta}}\ {\isacharparenleft}{\kern0pt}\isaconst{rga{\isachardot}{\kern0pt}cmVal}\ {\isacharparenleft}{\kern0pt}\isaconst{rga{\isachardot}{\kern0pt}gmkC}\ \isaconst{gmsRefl}\ \isavar{{\isasymrho}}{\isacharparenright}{\kern0pt}\ \isactrlbold {\isadigit{0}}{\isacharparenright}{\kern0pt}}%
}%
\SNIP{Hybrids-Paper-Statements:thm:rim-xallG-holds+1-0}{%
\isakeywordONE{thm}\isamarkupfalse%
\ rim{\isacharunderscore}{\kern0pt}xallG{\isacharunderscore}{\kern0pt}holds%
\isanewline%
}%
\SNIP{Hybrids-Paper-Statements:thm:rim-xallG-holds+1-1}{%
\isa{{\isasymlbrakk}\isaconst{rim{\isacharunderscore}{\kern0pt}host}\ \isavar{W}\ \isavar{HS}\ \isavar{ent}\ \isavar{adm}\ \isavar{imp}{\isacharsemicolon}{\kern0pt}\ {\isasymAnd}\isabound{A}{\isachardot}{\kern0pt}\ \isavar{jA}\ \isabound{A}\ {\isasymLongrightarrow}\ \isavar{adm}\ {\isacharparenleft}{\kern0pt}\isaconst{gms{\isacharunderscore}{\kern0pt}erT}\ \isabound{A}{\isacharparenright}{\kern0pt}{\isasymrbrakk}\ {\isasymLongrightarrow}\ \isaconst{gms{\isacharunderscore}{\kern0pt}xallG}\ {\isacharparenleft}{\kern0pt}\isaconst{rim{\isacharunderscore}{\kern0pt}host{\isachardot}{\kern0pt}rim{\isacharunderscore}{\kern0pt}sC}\ \isavar{ent}\ \isavar{adm}\ \isavar{imp}{\isacharparenright}{\kern0pt}\ {\isacharparenleft}{\kern0pt}\isaconst{rim{\isacharunderscore}{\kern0pt}host{\isachardot}{\kern0pt}rim{\isacharunderscore}{\kern0pt}sT}\ \isavar{ent}\ \isavar{adm}\ \isavar{imp}{\isacharparenright}{\kern0pt}\ {\isacharparenleft}{\kern0pt}\isaconst{rim{\isacharunderscore}{\kern0pt}host{\isachardot}{\kern0pt}rim{\isacharunderscore}{\kern0pt}sTE}\ \isavar{ent}\ \isavar{adm}\ \isavar{imp}{\isacharparenright}{\kern0pt}\ {\isacharparenleft}{\kern0pt}\isaconst{rim{\isacharunderscore}{\kern0pt}host{\isachardot}{\kern0pt}rim{\isacharunderscore}{\kern0pt}sE}\ \isavar{ent}\ \isavar{adm}\ \isavar{imp}{\isacharparenright}{\kern0pt}\ {\isacharparenleft}{\kern0pt}\isaconst{rim{\isacharunderscore}{\kern0pt}host{\isachardot}{\kern0pt}rim{\isacharunderscore}{\kern0pt}sEE}\ \isavar{ent}\ \isavar{adm}\ \isavar{imp}{\isacharparenright}{\kern0pt}\ {\isacharparenleft}{\kern0pt}{\isacharhash}{\kern0pt}{\isacharparenright}{\kern0pt}\ {\isacharbrackleft}{\kern0pt}{\isacharbrackright}{\kern0pt}\ \isaconst{gms{\isacharunderscore}{\kern0pt}subT}\ \isaconst{gms{\isacharunderscore}{\kern0pt}subO}\ \isaconst{gmsV}\ \isaconst{gml{\isacharunderscore}{\kern0pt}subT}\ \isaconst{gml{\isacharunderscore}{\kern0pt}subO}\ \isaconst{gmlV}\ \isaconst{gml{\isacharunderscore}{\kern0pt}liftT}\ \isaconst{gml{\isacharunderscore}{\kern0pt}liftO}\ \isaconst{gml{\isacharunderscore}{\kern0pt}instT}\ \isaconst{gml{\isacharunderscore}{\kern0pt}instO}\ \isaconst{gml{\isacharunderscore}{\kern0pt}inst{\isadigit{2}}O}\ \isaconst{gms{\isacharunderscore}{\kern0pt}erT}\ \isaconst{gms{\isacharunderscore}{\kern0pt}erO}\ \isaconst{gmlPi}\ \isaconst{gmlLam}\ \isaconst{gmlApp}\ \isaconst{gmsPi}\ \isaconst{gmsLam}\ \isaconst{gmsApp}\ \isavar{adm}\ \isavar{jA}\ \isaconst{gmlSig}\ \isaconst{gmlPair}\ \isaconst{gmlSpl}\ \isaconst{gml{\isacharunderscore}{\kern0pt}mPair}\ \isaconst{gmsSig}\ \isaconst{gmsPair}\ \isaconst{gmsE}\ \isaconst{gmlPlus}\ \isaconst{gmlInl}\ \isaconst{gmlInr}\ \isaconst{gmlCase}\ \isaconst{gml{\isacharunderscore}{\kern0pt}mInl}\ \isaconst{gml{\isacharunderscore}{\kern0pt}mInr}\ \isaconst{gmsPlus}\ \isaconst{gmsInl}\ \isaconst{gmsInr}\ \isaconst{gmsD}\ \isaconst{gmlId}\ \isaconst{gmlRefl}\ \isaconst{gmsId}\ \isaconst{gmsRefl}\ \isaconst{gmlFin}\ \isaconst{gmlFinEl}\ \isaconst{gmlFinRec}\ \isaconst{gmsFin}\ \isaconst{gmsFinEl}\ \isaconst{gmsFinRec}\ \isaconst{gmlNat}\ \isaconst{gmlZero}\ \isaconst{gmlSuc}\ \isaconst{gmlRec}\ \isaconst{gml{\isacharunderscore}{\kern0pt}mSuc}\ \isaconst{gmsNat}\ \isaconst{gmsZero}\ \isaconst{gmsSuc}\ \isaconst{gmsRec}}%
}%
\SNIP{Hybrids-Paper-Statements:thm:rim-xfin-holds+1-0}{%
\isakeywordONE{thm}\isamarkupfalse%
\ rim{\isacharunderscore}{\kern0pt}xfin{\isacharunderscore}{\kern0pt}holds%
\isanewline%
}%
\SNIP{Hybrids-Paper-Statements:thm:rim-xfin-holds+1-1}{%
\isa{\isaconst{rim{\isacharunderscore}{\kern0pt}host}\ \isavar{W}\ \isavar{HS}\ \isavar{ent}\ \isavar{adm}\ \isavar{imp}\ {\isasymLongrightarrow}\ \isaconst{gms{\isacharunderscore}{\kern0pt}xfin}\ {\isacharparenleft}{\kern0pt}\isaconst{rim{\isacharunderscore}{\kern0pt}host{\isachardot}{\kern0pt}rim{\isacharunderscore}{\kern0pt}sC}\ \isavar{ent}\ \isavar{adm}\ \isavar{imp}{\isacharparenright}{\kern0pt}\ {\isacharparenleft}{\kern0pt}\isaconst{rim{\isacharunderscore}{\kern0pt}host{\isachardot}{\kern0pt}rim{\isacharunderscore}{\kern0pt}sT}\ \isavar{ent}\ \isavar{adm}\ \isavar{imp}{\isacharparenright}{\kern0pt}\ {\isacharparenleft}{\kern0pt}\isaconst{rim{\isacharunderscore}{\kern0pt}host{\isachardot}{\kern0pt}rim{\isacharunderscore}{\kern0pt}sTE}\ \isavar{ent}\ \isavar{adm}\ \isavar{imp}{\isacharparenright}{\kern0pt}\ {\isacharparenleft}{\kern0pt}\isaconst{rim{\isacharunderscore}{\kern0pt}host{\isachardot}{\kern0pt}rim{\isacharunderscore}{\kern0pt}sE}\ \isavar{ent}\ \isavar{adm}\ \isavar{imp}{\isacharparenright}{\kern0pt}\ {\isacharparenleft}{\kern0pt}\isaconst{rim{\isacharunderscore}{\kern0pt}host{\isachardot}{\kern0pt}rim{\isacharunderscore}{\kern0pt}sEE}\ \isavar{ent}\ \isavar{adm}\ \isavar{imp}{\isacharparenright}{\kern0pt}\ {\isacharparenleft}{\kern0pt}{\isacharhash}{\kern0pt}{\isacharparenright}{\kern0pt}\ {\isacharbrackleft}{\kern0pt}{\isacharbrackright}{\kern0pt}\ \isaconst{gms{\isacharunderscore}{\kern0pt}subT}\ \isaconst{gms{\isacharunderscore}{\kern0pt}subO}\ \isaconst{gmsV}\ \isaconst{gml{\isacharunderscore}{\kern0pt}subT}\ \isaconst{gml{\isacharunderscore}{\kern0pt}subO}\ \isaconst{gmlV}\ \isaconst{gml{\isacharunderscore}{\kern0pt}liftT}\ \isaconst{gml{\isacharunderscore}{\kern0pt}liftO}\ \isaconst{gml{\isacharunderscore}{\kern0pt}instT}\ \isaconst{gml{\isacharunderscore}{\kern0pt}instO}\ \isaconst{gml{\isacharunderscore}{\kern0pt}inst{\isadigit{2}}O}\ \isaconst{gms{\isacharunderscore}{\kern0pt}erT}\ \isaconst{gms{\isacharunderscore}{\kern0pt}erO}\ \isaconst{gmlFin}\ \isaconst{gmlFinEl}\ \isaconst{gmlFinRec}\ \isaconst{gmsFin}\ \isaconst{gmsFinEl}\ \isaconst{gmsFinRec}}%
}%
\SNIP{Hybrids-Paper-Statements:thm:rim-xid-holds+1-0}{%
\isakeywordONE{thm}\isamarkupfalse%
\ rim{\isacharunderscore}{\kern0pt}xid{\isacharunderscore}{\kern0pt}holds%
\isanewline%
}%
\SNIP{Hybrids-Paper-Statements:thm:rim-xid-holds+1-1}{%
\isa{\isaconst{rim{\isacharunderscore}{\kern0pt}host}\ \isavar{W}\ \isavar{HS}\ \isavar{ent}\ \isavar{adm}\ \isavar{imp}\ {\isasymLongrightarrow}\ \isaconst{gms{\isacharunderscore}{\kern0pt}xid}\ {\isacharparenleft}{\kern0pt}\isaconst{rim{\isacharunderscore}{\kern0pt}host{\isachardot}{\kern0pt}rim{\isacharunderscore}{\kern0pt}sC}\ \isavar{ent}\ \isavar{adm}\ \isavar{imp}{\isacharparenright}{\kern0pt}\ {\isacharparenleft}{\kern0pt}\isaconst{rim{\isacharunderscore}{\kern0pt}host{\isachardot}{\kern0pt}rim{\isacharunderscore}{\kern0pt}sT}\ \isavar{ent}\ \isavar{adm}\ \isavar{imp}{\isacharparenright}{\kern0pt}\ {\isacharparenleft}{\kern0pt}\isaconst{rim{\isacharunderscore}{\kern0pt}host{\isachardot}{\kern0pt}rim{\isacharunderscore}{\kern0pt}sTE}\ \isavar{ent}\ \isavar{adm}\ \isavar{imp}{\isacharparenright}{\kern0pt}\ {\isacharparenleft}{\kern0pt}\isaconst{rim{\isacharunderscore}{\kern0pt}host{\isachardot}{\kern0pt}rim{\isacharunderscore}{\kern0pt}sE}\ \isavar{ent}\ \isavar{adm}\ \isavar{imp}{\isacharparenright}{\kern0pt}\ {\isacharparenleft}{\kern0pt}\isaconst{rim{\isacharunderscore}{\kern0pt}host{\isachardot}{\kern0pt}rim{\isacharunderscore}{\kern0pt}sEE}\ \isavar{ent}\ \isavar{adm}\ \isavar{imp}{\isacharparenright}{\kern0pt}\ {\isacharparenleft}{\kern0pt}{\isacharhash}{\kern0pt}{\isacharparenright}{\kern0pt}\ {\isacharbrackleft}{\kern0pt}{\isacharbrackright}{\kern0pt}\ \isaconst{gms{\isacharunderscore}{\kern0pt}subT}\ \isaconst{gms{\isacharunderscore}{\kern0pt}subO}\ \isaconst{gmsV}\ \isaconst{gml{\isacharunderscore}{\kern0pt}subT}\ \isaconst{gml{\isacharunderscore}{\kern0pt}subO}\ \isaconst{gmlV}\ \isaconst{gml{\isacharunderscore}{\kern0pt}liftT}\ \isaconst{gml{\isacharunderscore}{\kern0pt}liftO}\ \isaconst{gml{\isacharunderscore}{\kern0pt}instT}\ \isaconst{gml{\isacharunderscore}{\kern0pt}instO}\ \isaconst{gml{\isacharunderscore}{\kern0pt}inst{\isadigit{2}}O}\ \isaconst{gms{\isacharunderscore}{\kern0pt}erT}\ \isaconst{gms{\isacharunderscore}{\kern0pt}erO}\ \isaconst{gmlId}\ \isaconst{gmlRefl}\ \isaconst{gmsId}\ \isaconst{gmsRefl}}%
}%
\SNIP{Hybrids-Paper-Statements:thm:rim-xnat-holds+1-0}{%
\isakeywordONE{thm}\isamarkupfalse%
\ rim{\isacharunderscore}{\kern0pt}xnat{\isacharunderscore}{\kern0pt}holds%
\isanewline%
}%
\SNIP{Hybrids-Paper-Statements:thm:rim-xnat-holds+1-1}{%
\isa{\isaconst{rim{\isacharunderscore}{\kern0pt}host}\ \isavar{W}\ \isavar{HS}\ \isavar{ent}\ \isavar{adm}\ \isavar{imp}\ {\isasymLongrightarrow}\ \isaconst{gms{\isacharunderscore}{\kern0pt}xnat}\ {\isacharparenleft}{\kern0pt}\isaconst{rim{\isacharunderscore}{\kern0pt}host{\isachardot}{\kern0pt}rim{\isacharunderscore}{\kern0pt}sC}\ \isavar{ent}\ \isavar{adm}\ \isavar{imp}{\isacharparenright}{\kern0pt}\ {\isacharparenleft}{\kern0pt}\isaconst{rim{\isacharunderscore}{\kern0pt}host{\isachardot}{\kern0pt}rim{\isacharunderscore}{\kern0pt}sT}\ \isavar{ent}\ \isavar{adm}\ \isavar{imp}{\isacharparenright}{\kern0pt}\ {\isacharparenleft}{\kern0pt}\isaconst{rim{\isacharunderscore}{\kern0pt}host{\isachardot}{\kern0pt}rim{\isacharunderscore}{\kern0pt}sTE}\ \isavar{ent}\ \isavar{adm}\ \isavar{imp}{\isacharparenright}{\kern0pt}\ {\isacharparenleft}{\kern0pt}\isaconst{rim{\isacharunderscore}{\kern0pt}host{\isachardot}{\kern0pt}rim{\isacharunderscore}{\kern0pt}sE}\ \isavar{ent}\ \isavar{adm}\ \isavar{imp}{\isacharparenright}{\kern0pt}\ {\isacharparenleft}{\kern0pt}\isaconst{rim{\isacharunderscore}{\kern0pt}host{\isachardot}{\kern0pt}rim{\isacharunderscore}{\kern0pt}sEE}\ \isavar{ent}\ \isavar{adm}\ \isavar{imp}{\isacharparenright}{\kern0pt}\ {\isacharparenleft}{\kern0pt}{\isacharhash}{\kern0pt}{\isacharparenright}{\kern0pt}\ {\isacharbrackleft}{\kern0pt}{\isacharbrackright}{\kern0pt}\ \isaconst{gms{\isacharunderscore}{\kern0pt}subT}\ \isaconst{gms{\isacharunderscore}{\kern0pt}subO}\ \isaconst{gmsV}\ \isaconst{gml{\isacharunderscore}{\kern0pt}subT}\ \isaconst{gml{\isacharunderscore}{\kern0pt}subO}\ \isaconst{gmlV}\ \isaconst{gml{\isacharunderscore}{\kern0pt}liftT}\ \isaconst{gml{\isacharunderscore}{\kern0pt}liftO}\ \isaconst{gml{\isacharunderscore}{\kern0pt}instT}\ \isaconst{gml{\isacharunderscore}{\kern0pt}instO}\ \isaconst{gml{\isacharunderscore}{\kern0pt}inst{\isadigit{2}}O}\ \isaconst{gms{\isacharunderscore}{\kern0pt}erT}\ \isaconst{gms{\isacharunderscore}{\kern0pt}erO}\ \isaconst{gmlNat}\ \isaconst{gmlZero}\ \isaconst{gmlSuc}\ \isaconst{gmlRec}\ \isaconst{gml{\isacharunderscore}{\kern0pt}mSuc}\ \isaconst{gmsNat}\ \isaconst{gmsZero}\ \isaconst{gmsSuc}\ \isaconst{gmsRec}}%
}%
\SNIP{Hybrids-Paper-Statements:thm:rim-xpiG-holds+1-0}{%
\isakeywordONE{thm}\isamarkupfalse%
\ rim{\isacharunderscore}{\kern0pt}xpiG{\isacharunderscore}{\kern0pt}holds%
\isanewline%
}%
\SNIP{Hybrids-Paper-Statements:thm:rim-xpiG-holds+1-1}{%
\isa{{\isasymlbrakk}\isaconst{rim{\isacharunderscore}{\kern0pt}host}\ \isavar{W}\ \isavar{HS}\ \isavar{ent}\ \isavar{adm}\ \isavar{imp}{\isacharsemicolon}{\kern0pt}\ {\isasymAnd}\isabound{A}{\isachardot}{\kern0pt}\ \isavar{jAdm}\ \isabound{A}\ {\isasymLongrightarrow}\ \isavar{adm}\ {\isacharparenleft}{\kern0pt}\isaconst{gms{\isacharunderscore}{\kern0pt}erT}\ \isabound{A}{\isacharparenright}{\kern0pt}{\isasymrbrakk}\ {\isasymLongrightarrow}\ \isaconst{gms{\isacharunderscore}{\kern0pt}xpiG}\ {\isacharparenleft}{\kern0pt}\isaconst{rim{\isacharunderscore}{\kern0pt}host{\isachardot}{\kern0pt}rim{\isacharunderscore}{\kern0pt}sC}\ \isavar{ent}\ \isavar{adm}\ \isavar{imp}{\isacharparenright}{\kern0pt}\ {\isacharparenleft}{\kern0pt}\isaconst{rim{\isacharunderscore}{\kern0pt}host{\isachardot}{\kern0pt}rim{\isacharunderscore}{\kern0pt}sT}\ \isavar{ent}\ \isavar{adm}\ \isavar{imp}{\isacharparenright}{\kern0pt}\ {\isacharparenleft}{\kern0pt}\isaconst{rim{\isacharunderscore}{\kern0pt}host{\isachardot}{\kern0pt}rim{\isacharunderscore}{\kern0pt}sTE}\ \isavar{ent}\ \isavar{adm}\ \isavar{imp}{\isacharparenright}{\kern0pt}\ {\isacharparenleft}{\kern0pt}\isaconst{rim{\isacharunderscore}{\kern0pt}host{\isachardot}{\kern0pt}rim{\isacharunderscore}{\kern0pt}sE}\ \isavar{ent}\ \isavar{adm}\ \isavar{imp}{\isacharparenright}{\kern0pt}\ {\isacharparenleft}{\kern0pt}\isaconst{rim{\isacharunderscore}{\kern0pt}host{\isachardot}{\kern0pt}rim{\isacharunderscore}{\kern0pt}sEE}\ \isavar{ent}\ \isavar{adm}\ \isavar{imp}{\isacharparenright}{\kern0pt}\ {\isacharparenleft}{\kern0pt}{\isacharhash}{\kern0pt}{\isacharparenright}{\kern0pt}\ {\isacharbrackleft}{\kern0pt}{\isacharbrackright}{\kern0pt}\ \isaconst{gms{\isacharunderscore}{\kern0pt}subT}\ \isaconst{gms{\isacharunderscore}{\kern0pt}subO}\ \isaconst{gmsV}\ \isaconst{gml{\isacharunderscore}{\kern0pt}subT}\ \isaconst{gml{\isacharunderscore}{\kern0pt}subO}\ \isaconst{gmlV}\ \isaconst{gml{\isacharunderscore}{\kern0pt}liftT}\ \isaconst{gml{\isacharunderscore}{\kern0pt}liftO}\ \isaconst{gml{\isacharunderscore}{\kern0pt}instT}\ \isaconst{gml{\isacharunderscore}{\kern0pt}instO}\ \isaconst{gml{\isacharunderscore}{\kern0pt}inst{\isadigit{2}}O}\ \isaconst{gms{\isacharunderscore}{\kern0pt}erT}\ \isaconst{gms{\isacharunderscore}{\kern0pt}erO}\ \isaconst{gmlPi}\ \isaconst{gmlLam}\ \isaconst{gmlApp}\ \isaconst{gmsPi}\ \isaconst{gmsLam}\ \isaconst{gmsApp}\ \isavar{adm}\ \isavar{jAdm}}%
}%
\SNIP{Hybrids-Paper-Statements:thm:rim-xpl-holds+1-0}{%
\isakeywordONE{thm}\isamarkupfalse%
\ rim{\isacharunderscore}{\kern0pt}xpl{\isacharunderscore}{\kern0pt}holds%
\isanewline%
}%
\SNIP{Hybrids-Paper-Statements:thm:rim-xpl-holds+1-1}{%
\isa{\isaconst{rim{\isacharunderscore}{\kern0pt}host}\ \isavar{W}\ \isavar{HS}\ \isavar{ent}\ \isavar{adm}\ \isavar{imp}\ {\isasymLongrightarrow}\ \isaconst{gms{\isacharunderscore}{\kern0pt}xpl}\ {\isacharparenleft}{\kern0pt}\isaconst{rim{\isacharunderscore}{\kern0pt}host{\isachardot}{\kern0pt}rim{\isacharunderscore}{\kern0pt}sC}\ \isavar{ent}\ \isavar{adm}\ \isavar{imp}{\isacharparenright}{\kern0pt}\ {\isacharparenleft}{\kern0pt}\isaconst{rim{\isacharunderscore}{\kern0pt}host{\isachardot}{\kern0pt}rim{\isacharunderscore}{\kern0pt}sT}\ \isavar{ent}\ \isavar{adm}\ \isavar{imp}{\isacharparenright}{\kern0pt}\ {\isacharparenleft}{\kern0pt}\isaconst{rim{\isacharunderscore}{\kern0pt}host{\isachardot}{\kern0pt}rim{\isacharunderscore}{\kern0pt}sTE}\ \isavar{ent}\ \isavar{adm}\ \isavar{imp}{\isacharparenright}{\kern0pt}\ {\isacharparenleft}{\kern0pt}\isaconst{rim{\isacharunderscore}{\kern0pt}host{\isachardot}{\kern0pt}rim{\isacharunderscore}{\kern0pt}sE}\ \isavar{ent}\ \isavar{adm}\ \isavar{imp}{\isacharparenright}{\kern0pt}\ {\isacharparenleft}{\kern0pt}\isaconst{rim{\isacharunderscore}{\kern0pt}host{\isachardot}{\kern0pt}rim{\isacharunderscore}{\kern0pt}sEE}\ \isavar{ent}\ \isavar{adm}\ \isavar{imp}{\isacharparenright}{\kern0pt}\ {\isacharparenleft}{\kern0pt}{\isacharhash}{\kern0pt}{\isacharparenright}{\kern0pt}\ {\isacharbrackleft}{\kern0pt}{\isacharbrackright}{\kern0pt}\ \isaconst{gms{\isacharunderscore}{\kern0pt}subT}\ \isaconst{gms{\isacharunderscore}{\kern0pt}subO}\ \isaconst{gmsV}\ \isaconst{gml{\isacharunderscore}{\kern0pt}subT}\ \isaconst{gml{\isacharunderscore}{\kern0pt}subO}\ \isaconst{gmlV}\ \isaconst{gml{\isacharunderscore}{\kern0pt}liftT}\ \isaconst{gml{\isacharunderscore}{\kern0pt}liftO}\ \isaconst{gml{\isacharunderscore}{\kern0pt}instT}\ \isaconst{gml{\isacharunderscore}{\kern0pt}instO}\ \isaconst{gml{\isacharunderscore}{\kern0pt}inst{\isadigit{2}}O}\ \isaconst{gms{\isacharunderscore}{\kern0pt}erT}\ \isaconst{gms{\isacharunderscore}{\kern0pt}erO}\ \isaconst{gmlPlus}\ \isaconst{gmlInl}\ \isaconst{gmlInr}\ \isaconst{gmlCase}\ \isaconst{gml{\isacharunderscore}{\kern0pt}mInl}\ \isaconst{gml{\isacharunderscore}{\kern0pt}mInr}\ \isaconst{gmsPlus}\ \isaconst{gmsInl}\ \isaconst{gmsInr}\ \isaconst{gmsD}}%
}%
\SNIP{Hybrids-Paper-Statements:thm:rim-xsg-holds+1-0}{%
\isakeywordONE{thm}\isamarkupfalse%
\ rim{\isacharunderscore}{\kern0pt}xsg{\isacharunderscore}{\kern0pt}holds%
\isanewline%
}%
\SNIP{Hybrids-Paper-Statements:thm:rim-xsg-holds+1-1}{%
\isa{\isaconst{rim{\isacharunderscore}{\kern0pt}host}\ \isavar{W}\ \isavar{HS}\ \isavar{ent}\ \isavar{adm}\ \isavar{imp}\ {\isasymLongrightarrow}\ \isaconst{gms{\isacharunderscore}{\kern0pt}xsg}\ {\isacharparenleft}{\kern0pt}\isaconst{rim{\isacharunderscore}{\kern0pt}host{\isachardot}{\kern0pt}rim{\isacharunderscore}{\kern0pt}sC}\ \isavar{ent}\ \isavar{adm}\ \isavar{imp}{\isacharparenright}{\kern0pt}\ {\isacharparenleft}{\kern0pt}\isaconst{rim{\isacharunderscore}{\kern0pt}host{\isachardot}{\kern0pt}rim{\isacharunderscore}{\kern0pt}sT}\ \isavar{ent}\ \isavar{adm}\ \isavar{imp}{\isacharparenright}{\kern0pt}\ {\isacharparenleft}{\kern0pt}\isaconst{rim{\isacharunderscore}{\kern0pt}host{\isachardot}{\kern0pt}rim{\isacharunderscore}{\kern0pt}sTE}\ \isavar{ent}\ \isavar{adm}\ \isavar{imp}{\isacharparenright}{\kern0pt}\ {\isacharparenleft}{\kern0pt}\isaconst{rim{\isacharunderscore}{\kern0pt}host{\isachardot}{\kern0pt}rim{\isacharunderscore}{\kern0pt}sE}\ \isavar{ent}\ \isavar{adm}\ \isavar{imp}{\isacharparenright}{\kern0pt}\ {\isacharparenleft}{\kern0pt}\isaconst{rim{\isacharunderscore}{\kern0pt}host{\isachardot}{\kern0pt}rim{\isacharunderscore}{\kern0pt}sEE}\ \isavar{ent}\ \isavar{adm}\ \isavar{imp}{\isacharparenright}{\kern0pt}\ {\isacharparenleft}{\kern0pt}{\isacharhash}{\kern0pt}{\isacharparenright}{\kern0pt}\ {\isacharbrackleft}{\kern0pt}{\isacharbrackright}{\kern0pt}\ \isaconst{gms{\isacharunderscore}{\kern0pt}subT}\ \isaconst{gms{\isacharunderscore}{\kern0pt}subO}\ \isaconst{gmsV}\ \isaconst{gml{\isacharunderscore}{\kern0pt}subT}\ \isaconst{gml{\isacharunderscore}{\kern0pt}subO}\ \isaconst{gmlV}\ \isaconst{gml{\isacharunderscore}{\kern0pt}liftT}\ \isaconst{gml{\isacharunderscore}{\kern0pt}liftO}\ \isaconst{gml{\isacharunderscore}{\kern0pt}instT}\ \isaconst{gml{\isacharunderscore}{\kern0pt}instO}\ \isaconst{gml{\isacharunderscore}{\kern0pt}inst{\isadigit{2}}O}\ \isaconst{gms{\isacharunderscore}{\kern0pt}erT}\ \isaconst{gms{\isacharunderscore}{\kern0pt}erO}\ \isaconst{gmlSig}\ \isaconst{gmlPair}\ \isaconst{gmlSpl}\ \isaconst{gml{\isacharunderscore}{\kern0pt}mPair}\ \isaconst{gmsSig}\ \isaconst{gmsPair}\ \isaconst{gmsE}}%
}%
\SNIP{Hybrids-Paper-Statements:context:gcalc-sig-nind+1-0}{%
\isakeywordONE{context}\isamarkupfalse%
\ gcalc{\isacharunderscore}{\kern0pt}sig{\isacharunderscore}{\kern0pt}nind%
}%
\SNIP{Hybrids-Paper-Statements:thm:ir-nat-ind-sig+1-0}{%
\isakeywordONE{thm}\isamarkupfalse%
\ ir{\isacharunderscore}{\kern0pt}nat{\isacharunderscore}{\kern0pt}ind{\isacharunderscore}{\kern0pt}sig%
\isanewline%
}%
\SNIP{Hybrids-Paper-Statements:thm:ir-nat-ind-sig+1-1}{%
\isa{{\isasymlbrakk}\isaconst{gcalc{\isacharunderscore}{\kern0pt}sig{\isacharunderscore}{\kern0pt}nind}\ \isavar{W}\ \isavar{HS}\ \isavar{ent}{\isacharsemicolon}{\kern0pt}\ \isavar{ent}\ \isavar{{\isasymGamma}}\ {\isacharparenleft}{\kern0pt}{\isacharbrackleft}{\kern0pt}\isavar{i}{\isasymZpinj}\isactrlbold {\isadigit{0}}{\isacharbrackright}{\kern0pt}\isavar{c}{\isacharparenright}{\kern0pt}{\isacharsemicolon}{\kern0pt}\ \isavar{ent}\ {\isacharparenleft}{\kern0pt}\isaconst{trmVar}\ \isavar{i}\ \isactrlbold N\ {\isasymtriangleright}\ \isavar{c}\ {\isasymtriangleright}\ \isavar{{\isasymGamma}}{\isacharparenright}{\kern0pt}\ {\isacharparenleft}{\kern0pt}{\isacharbrackleft}{\kern0pt}\isavar{i}{\isasymZpinj}\isactrlbold S\ \isaconst{trmVar}\ \isavar{i}{\isacharbrackright}{\kern0pt}\isavar{c}{\isacharparenright}{\kern0pt}{\isacharsemicolon}{\kern0pt}\ \isavar{ent}\ \isavar{{\isasymGamma}}\ {\isacharparenleft}{\kern0pt}\isavar{a}\ \isactrlbold N{\isacharparenright}{\kern0pt}{\isacharsemicolon}{\kern0pt}\ \isavar{W}\ \isavar{c}{\isacharsemicolon}{\kern0pt}\ {\isasymnot}\ \isaconst{free}\ \isavar{i}\ \isavar{{\isasymGamma}}{\isasymrbrakk}\ {\isasymLongrightarrow}\ \isavar{ent}\ \isavar{{\isasymGamma}}\ {\isacharparenleft}{\kern0pt}{\isacharbrackleft}{\kern0pt}\isavar{i}{\isasymZpinj}\isavar{a}{\isacharbrackright}{\kern0pt}\isavar{c}{\isacharparenright}{\kern0pt}}%
}%
\SNIP{Hybrids-Paper-Statements:context:kur-fo+3-0}{%
\isakeywordONE{context}\isamarkupfalse%
\ kur{\isacharunderscore}{\kern0pt}fo%
}%
\SNIP{Hybrids-Paper-Statements:thm:zsx-tarski+1-0}{%
\isakeywordONE{thm}\isamarkupfalse%
\ zsx{\isacharunderscore}{\kern0pt}tarski%
\isanewline%
}%
\SNIP{Hybrids-Paper-Statements:thm:zsx-tarski+1-1}{%
\isa{{\isasymlbrakk}\isaconst{kur{\isacharunderscore}{\kern0pt}fo}\ \isavar{sS}\ \isavar{sEq}\ \isavar{sMem}\ \isavar{sAll}\ \isavar{W}\ \isavar{HS}\ \isavar{ent}\ \isavar{sPair}\ \isavar{sUni}\ \isavar{sSep}\ \isavar{sEmp}\ \isavar{sRep}{\isacharsemicolon}{\kern0pt}\ \isaconst{zf{\isacharunderscore}{\kern0pt}syntax{\isachardot}{\kern0pt}zz{\isacharunderscore}{\kern0pt}zwf}\ {\isasymlbrace}\isaconst{roNot}{\isasymrbrace}\ {\isasymlbrace}\isaconst{roOr}{\isasymrbrace}\ {\isasymlbrace}\isaconst{roEq}{\isasymrbrace}\ {\isadigit{1}}{\isadigit{0}}\ {\isadigit{1}}{\isadigit{1}}\ \isavar{{\isasymphi}}{\isacharsemicolon}{\kern0pt}\ \isaconst{fresh}\ {\isacharparenleft}{\kern0pt}\isaconst{length}\ \isavar{ts}{\isacharparenright}{\kern0pt}\ \isavar{{\isasymphi}}{\isacharsemicolon}{\kern0pt}\ \isaconst{wfcW}\ \isavar{W}\ \isavar{{\isasymGamma}}{\isacharsemicolon}{\kern0pt}\ \isavar{ent}\ \isavar{{\isasymGamma}}\ {\isacharparenleft}{\kern0pt}\isavar{sS}\ \isavar{e}{\isacharparenright}{\kern0pt}{\isacharsemicolon}{\kern0pt}\ {\isasymAnd}\isabound{i}{\isachardot}{\kern0pt}\ \isabound{i}\ {\isacharless}{\kern0pt}\ \isaconst{length}\ \isavar{ts}\ {\isasymLongrightarrow}\ \isavar{ent}\ \isavar{{\isasymGamma}}\ {\isacharparenleft}{\kern0pt}\isavar{sEq}\ {\isacharparenleft}{\kern0pt}\isaconst{fo{\isacharunderscore}{\kern0pt}env{\isachardot}{\kern0pt}prj}\ {\isacharparenleft}{\kern0pt}\isaconst{kur{\isacharunderscore}{\kern0pt}set{\isachardot}{\kern0pt}kur{\isacharunderscore}{\kern0pt}eh}\ \isavar{sMem}\ \isavar{sAll}\ \isavar{sUni}\ \isavar{sSep}{\isacharparenright}{\kern0pt}\ {\isacharparenleft}{\kern0pt}\isaconst{kur{\isacharunderscore}{\kern0pt}set{\isachardot}{\kern0pt}kur{\isacharunderscore}{\kern0pt}et}\ \isavar{sEq}\ \isavar{sMem}\ \isavar{sAll}\ \isavar{sUni}\ \isavar{sSep}{\isacharparenright}{\kern0pt}\ \isavar{sEmp}\ {\isacharparenleft}{\kern0pt}\isaconst{kur{\isacharunderscore}{\kern0pt}cnd{\isachardot}{\kern0pt}kc{\isacharunderscore}{\kern0pt}Cn}\ \isavar{sPair}\ \isavar{sUni}\ \isavar{sSep}\ \isavar{sEmp}\ \isavar{sRep}{\isacharparenright}{\kern0pt}\ {\isacharparenleft}{\kern0pt}\isactrlbold n\isabound{i}{\isacharparenright}{\kern0pt}\ \isavar{e}{\isacharparenright}{\kern0pt}\ {\isacharparenleft}{\kern0pt}\isavar{ts}\ {\isacharbang}{\kern0pt}\ \isabound{i}{\isacharparenright}{\kern0pt}{\isacharparenright}{\kern0pt}{\isasymrbrakk}\ {\isasymLongrightarrow}\ \isaconst{gcalc{\isacharunderscore}{\kern0pt}sig{\isachardot}{\kern0pt}zsx{\isacharunderscore}{\kern0pt}bic}\ \isavar{ent}\ \isavar{{\isasymGamma}}\ {\isacharparenleft}{\kern0pt}\isaconst{fo{\isacharunderscore}{\kern0pt}struct{\isachardot}{\kern0pt}zsx{\isacharunderscore}{\kern0pt}Sat}\ \isavar{sAll}\ {\isacharparenleft}{\kern0pt}{\isasymlambda}\isabound{x}\ \isabound{e}{\isachardot}{\kern0pt}\ \isavar{sPair}\ {\isacharparenleft}{\kern0pt}\isavar{sPair}\ \isabound{x}\ \isabound{x}{\isacharparenright}{\kern0pt}\ {\isacharparenleft}{\kern0pt}\isavar{sPair}\ \isabound{x}\ \isabound{e}{\isacharparenright}{\kern0pt}{\isacharparenright}{\kern0pt}\ {\isacharparenleft}{\kern0pt}\isaconst{kur{\isacharunderscore}{\kern0pt}fo{\isachardot}{\kern0pt}zsx{\isacharunderscore}{\kern0pt}At}\ \isavar{sEq}\ \isavar{sMem}\ \isavar{sAll}\ \isavar{sPair}\ \isavar{sUni}\ \isavar{sSep}\ \isavar{sEmp}\ \isavar{sRep}{\isacharparenright}{\kern0pt}\ {\isacharparenleft}{\kern0pt}\isactrlbold n{\isasymlbrace}\isavar{{\isasymphi}}{\isasymrbrace}{\isacharparenright}{\kern0pt}\ \isavar{e}{\isacharparenright}{\kern0pt}\ {\isacharparenleft}{\kern0pt}\isaconst{gzms}\ \isavar{ts}\ {\isasymdownharpoonleft}\ \isaconst{gset{\isacharunderscore}{\kern0pt}ops{\isachardot}{\kern0pt}gz{\isacharunderscore}{\kern0pt}tr}\ \isavar{sEq}\ \isavar{sMem}\ \isavar{sAll}\ \isavar{{\isasymphi}}{\isacharparenright}{\kern0pt}}%
}%
\SNIP{Hybrids-Paper-Statements:thm:zsx-Sat-cong-bic+1-0}{%
\isakeywordONE{thm}\isamarkupfalse%
\ zsx{\isacharunderscore}{\kern0pt}Sat{\isacharunderscore}{\kern0pt}cong{\isacharunderscore}{\kern0pt}bic%
\isanewline%
}%
\SNIP{Hybrids-Paper-Statements:thm:zsx-Sat-cong-bic+1-1}{%
\isa{{\isasymlbrakk}\isaconst{kur{\isacharunderscore}{\kern0pt}fo}\ \isavar{sS}\ \isavar{sEq}\ \isavar{sMem}\ \isavar{sAll}\ \isavar{W}\ \isavar{HS}\ \isavar{ent}\ \isavar{sPair}\ \isavar{sUni}\ \isavar{sSep}\ \isavar{sEmp}\ \isavar{sRep}{\isacharsemicolon}{\kern0pt}\ \isavar{ent}\ \isavar{{\isasymGamma}}\ {\isacharparenleft}{\kern0pt}\isavar{a}\ \isactrlbold {\isacharequal}{\kern0pt}\ \isavar{b}{\isacharparenright}{\kern0pt}{\isacharsemicolon}{\kern0pt}\ \isavar{W}\ \isavar{e}{\isasymrbrakk}\ {\isasymLongrightarrow}\ \isaconst{gcalc{\isacharunderscore}{\kern0pt}sig{\isachardot}{\kern0pt}zsx{\isacharunderscore}{\kern0pt}bic}\ \isavar{ent}\ \isavar{{\isasymGamma}}\ {\isacharparenleft}{\kern0pt}\isaconst{fo{\isacharunderscore}{\kern0pt}struct{\isachardot}{\kern0pt}zsx{\isacharunderscore}{\kern0pt}Sat}\ \isavar{sAll}\ {\isacharparenleft}{\kern0pt}{\isasymlambda}\isabound{x}\ \isabound{e}{\isachardot}{\kern0pt}\ \isavar{sPair}\ {\isacharparenleft}{\kern0pt}\isavar{sPair}\ \isabound{x}\ \isabound{x}{\isacharparenright}{\kern0pt}\ {\isacharparenleft}{\kern0pt}\isavar{sPair}\ \isabound{x}\ \isabound{e}{\isacharparenright}{\kern0pt}{\isacharparenright}{\kern0pt}\ {\isacharparenleft}{\kern0pt}\isaconst{kur{\isacharunderscore}{\kern0pt}fo{\isachardot}{\kern0pt}zsx{\isacharunderscore}{\kern0pt}At}\ \isavar{sEq}\ \isavar{sMem}\ \isavar{sAll}\ \isavar{sPair}\ \isavar{sUni}\ \isavar{sSep}\ \isavar{sEmp}\ \isavar{sRep}{\isacharparenright}{\kern0pt}\ \isavar{a}\ \isavar{e}{\isacharparenright}{\kern0pt}\ {\isacharparenleft}{\kern0pt}\isaconst{fo{\isacharunderscore}{\kern0pt}struct{\isachardot}{\kern0pt}zsx{\isacharunderscore}{\kern0pt}Sat}\ \isavar{sAll}\ {\isacharparenleft}{\kern0pt}{\isasymlambda}\isabound{x}\ \isabound{e}{\isachardot}{\kern0pt}\ \isavar{sPair}\ {\isacharparenleft}{\kern0pt}\isavar{sPair}\ \isabound{x}\ \isabound{x}{\isacharparenright}{\kern0pt}\ {\isacharparenleft}{\kern0pt}\isavar{sPair}\ \isabound{x}\ \isabound{e}{\isacharparenright}{\kern0pt}{\isacharparenright}{\kern0pt}\ {\isacharparenleft}{\kern0pt}\isaconst{kur{\isacharunderscore}{\kern0pt}fo{\isachardot}{\kern0pt}zsx{\isacharunderscore}{\kern0pt}At}\ \isavar{sEq}\ \isavar{sMem}\ \isavar{sAll}\ \isavar{sPair}\ \isavar{sUni}\ \isavar{sSep}\ \isavar{sEmp}\ \isavar{sRep}{\isacharparenright}{\kern0pt}\ \isavar{b}\ \isavar{e}{\isacharparenright}{\kern0pt}}%
}%
\SNIP{Hybrids-Paper-Statements:thm:zsx-atom-case+1-0}{%
\isakeywordONE{thm}\isamarkupfalse%
\ zsx{\isacharunderscore}{\kern0pt}atom{\isacharunderscore}{\kern0pt}case%
\isanewline%
}%
\SNIP{Hybrids-Paper-Statements:thm:zsx-atom-case+1-1}{%
\isa{{\isasymlbrakk}\isaconst{kur{\isacharunderscore}{\kern0pt}fo}\ \isavar{sS}\ \isavar{sEq}\ \isavar{sMem}\ \isavar{sAll}\ \isavar{W}\ \isavar{HS}\ \isavar{ent}\ \isavar{sPair}\ \isavar{sUni}\ \isavar{sSep}\ \isavar{sEmp}\ \isavar{sRep}{\isacharsemicolon}{\kern0pt}\ \isaconst{wfcW}\ \isavar{W}\ \isavar{{\isasymGamma}}{\isacharsemicolon}{\kern0pt}\ \isavar{ent}\ \isavar{{\isasymGamma}}\ {\isacharparenleft}{\kern0pt}\isavar{sS}\ \isavar{e}{\isacharparenright}{\kern0pt}{\isacharsemicolon}{\kern0pt}\ \isavar{p}\ {\isacharless}{\kern0pt}\ \isaconst{length}\ \isavar{ts}{\isacharsemicolon}{\kern0pt}\ \isavar{q}\ {\isacharless}{\kern0pt}\ \isaconst{length}\ \isavar{ts}{\isacharsemicolon}{\kern0pt}\ {\isasymAnd}\isabound{i}{\isachardot}{\kern0pt}\ \isabound{i}\ {\isacharless}{\kern0pt}\ \isaconst{length}\ \isavar{ts}\ {\isasymLongrightarrow}\ \isavar{ent}\ \isavar{{\isasymGamma}}\ {\isacharparenleft}{\kern0pt}\isavar{sEq}\ {\isacharparenleft}{\kern0pt}\isaconst{fo{\isacharunderscore}{\kern0pt}env{\isachardot}{\kern0pt}prj}\ {\isacharparenleft}{\kern0pt}\isaconst{kur{\isacharunderscore}{\kern0pt}set{\isachardot}{\kern0pt}kur{\isacharunderscore}{\kern0pt}eh}\ \isavar{sMem}\ \isavar{sAll}\ \isavar{sUni}\ \isavar{sSep}{\isacharparenright}{\kern0pt}\ {\isacharparenleft}{\kern0pt}\isaconst{kur{\isacharunderscore}{\kern0pt}set{\isachardot}{\kern0pt}kur{\isacharunderscore}{\kern0pt}et}\ \isavar{sEq}\ \isavar{sMem}\ \isavar{sAll}\ \isavar{sUni}\ \isavar{sSep}{\isacharparenright}{\kern0pt}\ \isavar{sEmp}\ {\isacharparenleft}{\kern0pt}\isaconst{kur{\isacharunderscore}{\kern0pt}cnd{\isachardot}{\kern0pt}kc{\isacharunderscore}{\kern0pt}Cn}\ \isavar{sPair}\ \isavar{sUni}\ \isavar{sSep}\ \isavar{sEmp}\ \isavar{sRep}{\isacharparenright}{\kern0pt}\ {\isacharparenleft}{\kern0pt}\isactrlbold n\isabound{i}{\isacharparenright}{\kern0pt}\ \isavar{e}{\isacharparenright}{\kern0pt}\ {\isacharparenleft}{\kern0pt}\isavar{ts}\ {\isacharbang}{\kern0pt}\ \isabound{i}{\isacharparenright}{\kern0pt}{\isacharparenright}{\kern0pt}{\isacharsemicolon}{\kern0pt}\ {\isasymAnd}\isabound{k}\ \isabound{t}\ \isabound{a}\ \isabound{b}{\isachardot}{\kern0pt}\ {\isacharbrackleft}{\kern0pt}\isabound{k}{\isasymZpinj}\isabound{t}{\isacharbrackright}{\kern0pt}\isavar{F}\ \isabound{a}\ \isabound{b}\ {\isacharequal}{\kern0pt}\ \isavar{F}\ {\isacharparenleft}{\kern0pt}{\isacharbrackleft}{\kern0pt}\isabound{k}{\isasymZpinj}\isabound{t}{\isacharbrackright}{\kern0pt}\isabound{a}{\isacharparenright}{\kern0pt}\ {\isacharparenleft}{\kern0pt}{\isacharbrackleft}{\kern0pt}\isabound{k}{\isasymZpinj}\isabound{t}{\isacharbrackright}{\kern0pt}\isabound{b}{\isacharparenright}{\kern0pt}{\isacharsemicolon}{\kern0pt}\ {\isasymAnd}\isabound{a}\ \isabound{b}{\isachardot}{\kern0pt}\ \isavar{W}\ {\isacharparenleft}{\kern0pt}\isavar{F}\ \isabound{a}\ \isabound{b}{\isacharparenright}{\kern0pt}\ {\isacharequal}{\kern0pt}\ {\isacharparenleft}{\kern0pt}\isavar{W}\ \isabound{a}\ {\isasymand}\ \isavar{W}\ \isabound{b}{\isacharparenright}{\kern0pt}{\isacharsemicolon}{\kern0pt}\ \isavar{ent}\ \isavar{{\isasymGamma}}\ {\isacharparenleft}{\kern0pt}\isactrlbold n{\isasymlbrace}\isavar{{\isasymphi}}{\isasymrbrace}\ \isactrlbold {\isacharequal}{\kern0pt}\ \isavar{c}{\isacharparenright}{\kern0pt}{\isacharsemicolon}{\kern0pt}\ \isaconst{gcalc{\isacharunderscore}{\kern0pt}sig{\isachardot}{\kern0pt}zsx{\isacharunderscore}{\kern0pt}bic}\ \isavar{ent}\ \isavar{{\isasymGamma}}\ {\isacharparenleft}{\kern0pt}\isaconst{kur{\isacharunderscore}{\kern0pt}fo{\isachardot}{\kern0pt}zsx{\isacharunderscore}{\kern0pt}At}\ \isavar{sEq}\ \isavar{sMem}\ \isavar{sAll}\ \isavar{sPair}\ \isavar{sUni}\ \isavar{sSep}\ \isavar{sEmp}\ \isavar{sRep}\ \isavar{c}\ \isavar{e}{\isacharparenright}{\kern0pt}\ {\isacharparenleft}{\kern0pt}\isavar{F}\ {\isacharparenleft}{\kern0pt}\isaconst{fo{\isacharunderscore}{\kern0pt}env{\isachardot}{\kern0pt}prj}\ {\isacharparenleft}{\kern0pt}\isaconst{kur{\isacharunderscore}{\kern0pt}set{\isachardot}{\kern0pt}kur{\isacharunderscore}{\kern0pt}eh}\ \isavar{sMem}\ \isavar{sAll}\ \isavar{sUni}\ \isavar{sSep}{\isacharparenright}{\kern0pt}\ {\isacharparenleft}{\kern0pt}\isaconst{kur{\isacharunderscore}{\kern0pt}set{\isachardot}{\kern0pt}kur{\isacharunderscore}{\kern0pt}et}\ \isavar{sEq}\ \isavar{sMem}\ \isavar{sAll}\ \isavar{sUni}\ \isavar{sSep}{\isacharparenright}{\kern0pt}\ \isavar{sEmp}\ {\isacharparenleft}{\kern0pt}\isaconst{kur{\isacharunderscore}{\kern0pt}cnd{\isachardot}{\kern0pt}kc{\isacharunderscore}{\kern0pt}Cn}\ \isavar{sPair}\ \isavar{sUni}\ \isavar{sSep}\ \isavar{sEmp}\ \isavar{sRep}{\isacharparenright}{\kern0pt}\ {\isacharparenleft}{\kern0pt}\isaconst{rga{\isachardot}{\kern0pt}zsx{\isacharunderscore}{\kern0pt}ix}\ \isavar{c}{\isacharparenright}{\kern0pt}\ \isavar{e}{\isacharparenright}{\kern0pt}\ {\isacharparenleft}{\kern0pt}\isaconst{fo{\isacharunderscore}{\kern0pt}env{\isachardot}{\kern0pt}prj}\ {\isacharparenleft}{\kern0pt}\isaconst{kur{\isacharunderscore}{\kern0pt}set{\isachardot}{\kern0pt}kur{\isacharunderscore}{\kern0pt}eh}\ \isavar{sMem}\ \isavar{sAll}\ \isavar{sUni}\ \isavar{sSep}{\isacharparenright}{\kern0pt}\ {\isacharparenleft}{\kern0pt}\isaconst{kur{\isacharunderscore}{\kern0pt}set{\isachardot}{\kern0pt}kur{\isacharunderscore}{\kern0pt}et}\ \isavar{sEq}\ \isavar{sMem}\ \isavar{sAll}\ \isavar{sUni}\ \isavar{sSep}{\isacharparenright}{\kern0pt}\ \isavar{sEmp}\ {\isacharparenleft}{\kern0pt}\isaconst{kur{\isacharunderscore}{\kern0pt}cnd{\isachardot}{\kern0pt}kc{\isacharunderscore}{\kern0pt}Cn}\ \isavar{sPair}\ \isavar{sUni}\ \isavar{sSep}\ \isavar{sEmp}\ \isavar{sRep}{\isacharparenright}{\kern0pt}\ {\isacharparenleft}{\kern0pt}\isaconst{rga{\isachardot}{\kern0pt}zsx{\isacharunderscore}{\kern0pt}jx}\ \isavar{c}{\isacharparenright}{\kern0pt}\ \isavar{e}{\isacharparenright}{\kern0pt}{\isacharparenright}{\kern0pt}{\isacharsemicolon}{\kern0pt}\ \isaconst{gcalc{\isacharunderscore}{\kern0pt}sig{\isachardot}{\kern0pt}zsx{\isacharunderscore}{\kern0pt}bic}\ \isavar{ent}\ \isavar{{\isasymGamma}}\ {\isacharparenleft}{\kern0pt}\isaconst{fo{\isacharunderscore}{\kern0pt}struct{\isachardot}{\kern0pt}zsx{\isacharunderscore}{\kern0pt}Sat}\ \isavar{sAll}\ {\isacharparenleft}{\kern0pt}{\isasymlambda}\isabound{x}\ \isabound{e}{\isachardot}{\kern0pt}\ \isavar{sPair}\ {\isacharparenleft}{\kern0pt}\isavar{sPair}\ \isabound{x}\ \isabound{x}{\isacharparenright}{\kern0pt}\ {\isacharparenleft}{\kern0pt}\isavar{sPair}\ \isabound{x}\ \isabound{e}{\isacharparenright}{\kern0pt}{\isacharparenright}{\kern0pt}\ {\isacharparenleft}{\kern0pt}\isaconst{kur{\isacharunderscore}{\kern0pt}fo{\isachardot}{\kern0pt}zsx{\isacharunderscore}{\kern0pt}At}\ \isavar{sEq}\ \isavar{sMem}\ \isavar{sAll}\ \isavar{sPair}\ \isavar{sUni}\ \isavar{sSep}\ \isavar{sEmp}\ \isavar{sRep}{\isacharparenright}{\kern0pt}\ \isavar{c}\ \isavar{e}{\isacharparenright}{\kern0pt}\ {\isacharparenleft}{\kern0pt}\isaconst{kur{\isacharunderscore}{\kern0pt}fo{\isachardot}{\kern0pt}zsx{\isacharunderscore}{\kern0pt}At}\ \isavar{sEq}\ \isavar{sMem}\ \isavar{sAll}\ \isavar{sPair}\ \isavar{sUni}\ \isavar{sSep}\ \isavar{sEmp}\ \isavar{sRep}\ \isavar{c}\ \isavar{e}{\isacharparenright}{\kern0pt}{\isacharsemicolon}{\kern0pt}\ \isavar{ent}\ \isavar{{\isasymGamma}}\ {\isacharparenleft}{\kern0pt}\isaconst{rga{\isachardot}{\kern0pt}zsx{\isacharunderscore}{\kern0pt}ix}\ \isavar{c}\ \isactrlbold {\isacharequal}{\kern0pt}\ \isactrlbold n\isavar{p}{\isacharparenright}{\kern0pt}{\isacharsemicolon}{\kern0pt}\ \isavar{ent}\ \isavar{{\isasymGamma}}\ {\isacharparenleft}{\kern0pt}\isaconst{rga{\isachardot}{\kern0pt}zsx{\isacharunderscore}{\kern0pt}jx}\ \isavar{c}\ \isactrlbold {\isacharequal}{\kern0pt}\ \isactrlbold n\isavar{q}{\isacharparenright}{\kern0pt}{\isasymrbrakk}\ {\isasymLongrightarrow}\ \isaconst{gcalc{\isacharunderscore}{\kern0pt}sig{\isachardot}{\kern0pt}zsx{\isacharunderscore}{\kern0pt}bic}\ \isavar{ent}\ \isavar{{\isasymGamma}}\ {\isacharparenleft}{\kern0pt}\isaconst{fo{\isacharunderscore}{\kern0pt}struct{\isachardot}{\kern0pt}zsx{\isacharunderscore}{\kern0pt}Sat}\ \isavar{sAll}\ {\isacharparenleft}{\kern0pt}{\isasymlambda}\isabound{x}\ \isabound{e}{\isachardot}{\kern0pt}\ \isavar{sPair}\ {\isacharparenleft}{\kern0pt}\isavar{sPair}\ \isabound{x}\ \isabound{x}{\isacharparenright}{\kern0pt}\ {\isacharparenleft}{\kern0pt}\isavar{sPair}\ \isabound{x}\ \isabound{e}{\isacharparenright}{\kern0pt}{\isacharparenright}{\kern0pt}\ {\isacharparenleft}{\kern0pt}\isaconst{kur{\isacharunderscore}{\kern0pt}fo{\isachardot}{\kern0pt}zsx{\isacharunderscore}{\kern0pt}At}\ \isavar{sEq}\ \isavar{sMem}\ \isavar{sAll}\ \isavar{sPair}\ \isavar{sUni}\ \isavar{sSep}\ \isavar{sEmp}\ \isavar{sRep}{\isacharparenright}{\kern0pt}\ {\isacharparenleft}{\kern0pt}\isactrlbold n{\isasymlbrace}\isavar{{\isasymphi}}{\isasymrbrace}{\isacharparenright}{\kern0pt}\ \isavar{e}{\isacharparenright}{\kern0pt}\ {\isacharparenleft}{\kern0pt}\isavar{F}\ {\isacharparenleft}{\kern0pt}\isavar{ts}\ {\isacharbang}{\kern0pt}\ \isavar{p}{\isacharparenright}{\kern0pt}\ {\isacharparenleft}{\kern0pt}\isavar{ts}\ {\isacharbang}{\kern0pt}\ \isavar{q}{\isacharparenright}{\kern0pt}{\isacharparenright}{\kern0pt}}%
}%
\SNIP{Hybrids-Paper-Statements:thm:zsx-tarski-closed+1-0}{%
\isakeywordONE{thm}\isamarkupfalse%
\ zsx{\isacharunderscore}{\kern0pt}tarski{\isacharunderscore}{\kern0pt}closed%
\isanewline%
}%
\SNIP{Hybrids-Paper-Statements:thm:zsx-tarski-closed+1-1}{%
\isa{{\isasymlbrakk}\isaconst{kur{\isacharunderscore}{\kern0pt}fo}\ \isavar{sS}\ \isavar{sEq}\ \isavar{sMem}\ \isavar{sAll}\ \isavar{W}\ \isavar{HS}\ \isavar{ent}\ \isavar{sPair}\ \isavar{sUni}\ \isavar{sSep}\ \isavar{sEmp}\ \isavar{sRep}{\isacharsemicolon}{\kern0pt}\ \isaconst{zf{\isacharunderscore}{\kern0pt}syntax{\isachardot}{\kern0pt}zz{\isacharunderscore}{\kern0pt}zwf}\ {\isasymlbrace}\isaconst{roNot}{\isasymrbrace}\ {\isasymlbrace}\isaconst{roOr}{\isasymrbrace}\ {\isasymlbrace}\isaconst{roEq}{\isasymrbrace}\ {\isadigit{1}}{\isadigit{0}}\ {\isadigit{1}}{\isadigit{1}}\ \isavar{{\isasymphi}}{\isacharsemicolon}{\kern0pt}\ \isaconst{Syntax{\isacharunderscore}{\kern0pt}Term{\isachardot}{\kern0pt}closed}\ \isavar{{\isasymphi}}{\isacharsemicolon}{\kern0pt}\ \isaconst{wfcW}\ \isavar{W}\ \isavar{{\isasymGamma}}{\isacharsemicolon}{\kern0pt}\ \isavar{ent}\ \isavar{{\isasymGamma}}\ {\isacharparenleft}{\kern0pt}\isavar{sS}\ \isavar{e}{\isacharparenright}{\kern0pt}{\isasymrbrakk}\ {\isasymLongrightarrow}\ \isaconst{gcalc{\isacharunderscore}{\kern0pt}sig{\isachardot}{\kern0pt}zsx{\isacharunderscore}{\kern0pt}bic}\ \isavar{ent}\ \isavar{{\isasymGamma}}\ {\isacharparenleft}{\kern0pt}\isaconst{fo{\isacharunderscore}{\kern0pt}struct{\isachardot}{\kern0pt}zsx{\isacharunderscore}{\kern0pt}Sat}\ \isavar{sAll}\ {\isacharparenleft}{\kern0pt}{\isasymlambda}\isabound{x}\ \isabound{e}{\isachardot}{\kern0pt}\ \isavar{sPair}\ {\isacharparenleft}{\kern0pt}\isavar{sPair}\ \isabound{x}\ \isabound{x}{\isacharparenright}{\kern0pt}\ {\isacharparenleft}{\kern0pt}\isavar{sPair}\ \isabound{x}\ \isabound{e}{\isacharparenright}{\kern0pt}{\isacharparenright}{\kern0pt}\ {\isacharparenleft}{\kern0pt}\isaconst{kur{\isacharunderscore}{\kern0pt}fo{\isachardot}{\kern0pt}zsx{\isacharunderscore}{\kern0pt}At}\ \isavar{sEq}\ \isavar{sMem}\ \isavar{sAll}\ \isavar{sPair}\ \isavar{sUni}\ \isavar{sSep}\ \isavar{sEmp}\ \isavar{sRep}{\isacharparenright}{\kern0pt}\ {\isacharparenleft}{\kern0pt}\isactrlbold n{\isasymlbrace}\isavar{{\isasymphi}}{\isasymrbrace}{\isacharparenright}{\kern0pt}\ \isavar{e}{\isacharparenright}{\kern0pt}\ {\isacharparenleft}{\kern0pt}\isaconst{gset{\isacharunderscore}{\kern0pt}ops{\isachardot}{\kern0pt}gz{\isacharunderscore}{\kern0pt}tr}\ \isavar{sEq}\ \isavar{sMem}\ \isavar{sAll}\ \isavar{{\isasymphi}}{\isacharparenright}{\kern0pt}}%
}%
\SNIP{Hybrids-Paper-Statements:thm:zsx-tr4-bic+1-0}{%
\isakeywordONE{thm}\isamarkupfalse%
\ zsx{\isacharunderscore}{\kern0pt}tr{\isadigit{4}}{\isacharunderscore}{\kern0pt}bic%
\isanewline%
}%
\SNIP{Hybrids-Paper-Statements:thm:zsx-tr4-bic+1-1}{%
\isa{{\isasymlbrakk}\isaconst{kur{\isacharunderscore}{\kern0pt}fo}\ \isavar{sS}\ \isavar{sEq}\ \isavar{sMem}\ \isavar{sAll}\ \isavar{W}\ \isavar{HS}\ \isavar{ent}\ \isavar{sPair}\ \isavar{sUni}\ \isavar{sSep}\ \isavar{sEmp}\ \isavar{sRep}{\isacharsemicolon}{\kern0pt}\ {\isasymAnd}\isabound{k}\ \isabound{t}\ \isabound{a}\ \isabound{b}{\isachardot}{\kern0pt}\ {\isacharbrackleft}{\kern0pt}\isabound{k}{\isasymZpinj}\isabound{t}{\isacharbrackright}{\kern0pt}\isavar{F}\ \isabound{a}\ \isabound{b}\ {\isacharequal}{\kern0pt}\ \isavar{F}\ {\isacharparenleft}{\kern0pt}{\isacharbrackleft}{\kern0pt}\isabound{k}{\isasymZpinj}\isabound{t}{\isacharbrackright}{\kern0pt}\isabound{a}{\isacharparenright}{\kern0pt}\ {\isacharparenleft}{\kern0pt}{\isacharbrackleft}{\kern0pt}\isabound{k}{\isasymZpinj}\isabound{t}{\isacharbrackright}{\kern0pt}\isabound{b}{\isacharparenright}{\kern0pt}{\isacharsemicolon}{\kern0pt}\ {\isasymAnd}\isabound{a}\ \isabound{b}{\isachardot}{\kern0pt}\ \isavar{W}\ {\isacharparenleft}{\kern0pt}\isavar{F}\ \isabound{a}\ \isabound{b}{\isacharparenright}{\kern0pt}\ {\isacharequal}{\kern0pt}\ {\isacharparenleft}{\kern0pt}\isavar{W}\ \isabound{a}\ {\isasymand}\ \isavar{W}\ \isabound{b}{\isacharparenright}{\kern0pt}{\isacharsemicolon}{\kern0pt}\ \isavar{ent}\ \isavar{{\isasymGamma}}\ {\isacharparenleft}{\kern0pt}\isavar{ia}\ \isactrlbold {\isacharequal}{\kern0pt}\ \isavar{i{\isacharprime}{\kern0pt}}{\isacharparenright}{\kern0pt}{\isacharsemicolon}{\kern0pt}\ \isavar{ent}\ \isavar{{\isasymGamma}}\ {\isacharparenleft}{\kern0pt}\isavar{ja}\ \isactrlbold {\isacharequal}{\kern0pt}\ \isavar{j{\isacharprime}{\kern0pt}}{\isacharparenright}{\kern0pt}{\isacharsemicolon}{\kern0pt}\ \isavar{ent}\ \isavar{{\isasymGamma}}\ {\isacharparenleft}{\kern0pt}\isavar{sEq}\ {\isacharparenleft}{\kern0pt}\isaconst{fo{\isacharunderscore}{\kern0pt}env{\isachardot}{\kern0pt}prj}\ {\isacharparenleft}{\kern0pt}\isaconst{kur{\isacharunderscore}{\kern0pt}set{\isachardot}{\kern0pt}kur{\isacharunderscore}{\kern0pt}eh}\ \isavar{sMem}\ \isavar{sAll}\ \isavar{sUni}\ \isavar{sSep}{\isacharparenright}{\kern0pt}\ {\isacharparenleft}{\kern0pt}\isaconst{kur{\isacharunderscore}{\kern0pt}set{\isachardot}{\kern0pt}kur{\isacharunderscore}{\kern0pt}et}\ \isavar{sEq}\ \isavar{sMem}\ \isavar{sAll}\ \isavar{sUni}\ \isavar{sSep}{\isacharparenright}{\kern0pt}\ \isavar{sEmp}\ {\isacharparenleft}{\kern0pt}\isaconst{kur{\isacharunderscore}{\kern0pt}cnd{\isachardot}{\kern0pt}kc{\isacharunderscore}{\kern0pt}Cn}\ \isavar{sPair}\ \isavar{sUni}\ \isavar{sSep}\ \isavar{sEmp}\ \isavar{sRep}{\isacharparenright}{\kern0pt}\ \isavar{i{\isacharprime}{\kern0pt}}\ \isavar{e}{\isacharparenright}{\kern0pt}\ \isavar{x}{\isacharparenright}{\kern0pt}{\isacharsemicolon}{\kern0pt}\ \isavar{ent}\ \isavar{{\isasymGamma}}\ {\isacharparenleft}{\kern0pt}\isavar{sEq}\ {\isacharparenleft}{\kern0pt}\isaconst{fo{\isacharunderscore}{\kern0pt}env{\isachardot}{\kern0pt}prj}\ {\isacharparenleft}{\kern0pt}\isaconst{kur{\isacharunderscore}{\kern0pt}set{\isachardot}{\kern0pt}kur{\isacharunderscore}{\kern0pt}eh}\ \isavar{sMem}\ \isavar{sAll}\ \isavar{sUni}\ \isavar{sSep}{\isacharparenright}{\kern0pt}\ {\isacharparenleft}{\kern0pt}\isaconst{kur{\isacharunderscore}{\kern0pt}set{\isachardot}{\kern0pt}kur{\isacharunderscore}{\kern0pt}et}\ \isavar{sEq}\ \isavar{sMem}\ \isavar{sAll}\ \isavar{sUni}\ \isavar{sSep}{\isacharparenright}{\kern0pt}\ \isavar{sEmp}\ {\isacharparenleft}{\kern0pt}\isaconst{kur{\isacharunderscore}{\kern0pt}cnd{\isachardot}{\kern0pt}kc{\isacharunderscore}{\kern0pt}Cn}\ \isavar{sPair}\ \isavar{sUni}\ \isavar{sSep}\ \isavar{sEmp}\ \isavar{sRep}{\isacharparenright}{\kern0pt}\ \isavar{j{\isacharprime}{\kern0pt}}\ \isavar{e}{\isacharparenright}{\kern0pt}\ \isavar{y}{\isacharparenright}{\kern0pt}{\isacharsemicolon}{\kern0pt}\ \isavar{W}\ \isavar{e}{\isasymrbrakk}\ {\isasymLongrightarrow}\ \isaconst{gcalc{\isacharunderscore}{\kern0pt}sig{\isachardot}{\kern0pt}zsx{\isacharunderscore}{\kern0pt}bic}\ \isavar{ent}\ \isavar{{\isasymGamma}}\ {\isacharparenleft}{\kern0pt}\isavar{F}\ {\isacharparenleft}{\kern0pt}\isaconst{fo{\isacharunderscore}{\kern0pt}env{\isachardot}{\kern0pt}prj}\ {\isacharparenleft}{\kern0pt}\isaconst{kur{\isacharunderscore}{\kern0pt}set{\isachardot}{\kern0pt}kur{\isacharunderscore}{\kern0pt}eh}\ \isavar{sMem}\ \isavar{sAll}\ \isavar{sUni}\ \isavar{sSep}{\isacharparenright}{\kern0pt}\ {\isacharparenleft}{\kern0pt}\isaconst{kur{\isacharunderscore}{\kern0pt}set{\isachardot}{\kern0pt}kur{\isacharunderscore}{\kern0pt}et}\ \isavar{sEq}\ \isavar{sMem}\ \isavar{sAll}\ \isavar{sUni}\ \isavar{sSep}{\isacharparenright}{\kern0pt}\ \isavar{sEmp}\ {\isacharparenleft}{\kern0pt}\isaconst{kur{\isacharunderscore}{\kern0pt}cnd{\isachardot}{\kern0pt}kc{\isacharunderscore}{\kern0pt}Cn}\ \isavar{sPair}\ \isavar{sUni}\ \isavar{sSep}\ \isavar{sEmp}\ \isavar{sRep}{\isacharparenright}{\kern0pt}\ \isavar{ia}\ \isavar{e}{\isacharparenright}{\kern0pt}\ {\isacharparenleft}{\kern0pt}\isaconst{fo{\isacharunderscore}{\kern0pt}env{\isachardot}{\kern0pt}prj}\ {\isacharparenleft}{\kern0pt}\isaconst{kur{\isacharunderscore}{\kern0pt}set{\isachardot}{\kern0pt}kur{\isacharunderscore}{\kern0pt}eh}\ \isavar{sMem}\ \isavar{sAll}\ \isavar{sUni}\ \isavar{sSep}{\isacharparenright}{\kern0pt}\ {\isacharparenleft}{\kern0pt}\isaconst{kur{\isacharunderscore}{\kern0pt}set{\isachardot}{\kern0pt}kur{\isacharunderscore}{\kern0pt}et}\ \isavar{sEq}\ \isavar{sMem}\ \isavar{sAll}\ \isavar{sUni}\ \isavar{sSep}{\isacharparenright}{\kern0pt}\ \isavar{sEmp}\ {\isacharparenleft}{\kern0pt}\isaconst{kur{\isacharunderscore}{\kern0pt}cnd{\isachardot}{\kern0pt}kc{\isacharunderscore}{\kern0pt}Cn}\ \isavar{sPair}\ \isavar{sUni}\ \isavar{sSep}\ \isavar{sEmp}\ \isavar{sRep}{\isacharparenright}{\kern0pt}\ \isavar{ja}\ \isavar{e}{\isacharparenright}{\kern0pt}{\isacharparenright}{\kern0pt}\ {\isacharparenleft}{\kern0pt}\isavar{F}\ \isavar{x}\ \isavar{y}{\isacharparenright}{\kern0pt}}%
}%
\SNIP{Hybrids-Paper-Statements:context:prf-derives-primrec+1-0}{%
\isakeywordONE{context}\isamarkupfalse%
\ prf{\isacharunderscore}{\kern0pt}derives{\isacharunderscore}{\kern0pt}primrec%
}%
\SNIP{Hybrids-Paper-Statements:thm:n2pr-provesI+1-0}{%
\isakeywordONE{thm}\isamarkupfalse%
\ n{\isadigit{2}}pr{\isacharunderscore}{\kern0pt}provesI%
\isanewline%
}%
\SNIP{Hybrids-Paper-Statements:thm:n2pr-provesI+1-1}{%
\isa{{\isasymlbrakk}\isaconst{prf{\isacharunderscore}{\kern0pt}derives{\isacharunderscore}{\kern0pt}primrec}\ \isavar{derives}{\isacharsemicolon}{\kern0pt}\ \isaconst{n{\isadigit{2}}pr}\ {\isacharparenleft}{\kern0pt}{\isasymlambda}\isabound{x}\ \isabound{y}{\isachardot}{\kern0pt}\ {\isasymlbrace}\isavar{P}\ \isabound{x}\ \isabound{y}{\isasymrbrace}{\isacharparenright}{\kern0pt}{\isacharsemicolon}{\kern0pt}\ \isaconst{n{\isadigit{2}}pr}\ {\isacharparenleft}{\kern0pt}{\isasymlambda}\isabound{x}\ \isabound{y}{\isachardot}{\kern0pt}\ {\isasymlbrace}\isavar{H}\ \isabound{x}\ \isabound{y}{\isasymrbrace}{\isacharparenright}{\kern0pt}{\isacharsemicolon}{\kern0pt}\ \isaconst{n{\isadigit{2}}pr}\ {\isacharparenleft}{\kern0pt}{\isasymlambda}\isabound{x}\ \isabound{y}{\isachardot}{\kern0pt}\ {\isasymlbrace}\isavar{c}\ \isabound{x}\ \isabound{y}{\isasymrbrace}{\isacharparenright}{\kern0pt}{\isasymrbrakk}\ {\isasymLongrightarrow}\ \isaconst{n{\isadigit{2}}pr}\ {\isacharparenleft}{\kern0pt}{\isasymlambda}\isabound{x}\ \isabound{y}{\isachardot}{\kern0pt}\ {\isasymlbrace}\isaconst{prf{\isacharunderscore}{\kern0pt}derives{\isachardot}{\kern0pt}proves}\ \isavar{derives}\ {\isacharparenleft}{\kern0pt}\isavar{P}\ \isabound{x}\ \isabound{y}{\isacharparenright}{\kern0pt}\ {\isacharparenleft}{\kern0pt}\isavar{H}\ \isabound{x}\ \isabound{y}{\isacharparenright}{\kern0pt}\ {\isacharparenleft}{\kern0pt}\isavar{c}\ \isabound{x}\ \isabound{y}{\isacharparenright}{\kern0pt}{\isasymrbrace}{\isacharparenright}{\kern0pt}}%
}%
\SNIP{Hybrids-Paper-Statements:context:zf-syntax+1-0}{%
\isakeywordONE{context}\isamarkupfalse%
\ zf{\isacharunderscore}{\kern0pt}syntax%
}%
\SNIP{Hybrids-Paper-Statements:thm:pr-ax+1-0}{%
\isakeywordONE{thm}\isamarkupfalse%
\ pr{\isacharunderscore}{\kern0pt}ax%
\isanewline%
}%
\SNIP{Hybrids-Paper-Statements:thm:pr-ax+1-1}{%
\isa{{\isasymlbrakk}\isaconst{zf{\isacharunderscore}{\kern0pt}syntax}\ \isavar{oprNeg}\ \isavar{oprOr}\ \isavar{oprEq}\ \isavar{oprIn}\ \isavar{oprAll}{\isacharsemicolon}{\kern0pt}\ \isaconst{zf{\isacharunderscore}{\kern0pt}syntax{\isachardot}{\kern0pt}zf{\isacharunderscore}{\kern0pt}axiom}\ \isavar{oprNeg}\ \isavar{oprOr}\ \isavar{oprEq}\ \isavar{oprIn}\ \isavar{oprAll}\ \isavar{withAC}\ \isavar{c}{\isasymrbrakk}\ {\isasymLongrightarrow}\ \isaconst{zf{\isacharunderscore}{\kern0pt}syntax{\isachardot}{\kern0pt}derives}\ \isavar{oprNeg}\ \isavar{oprOr}\ \isavar{oprEq}\ \isavar{oprIn}\ \isavar{oprAll}\ \isavar{withAC}\ \isavar{P}\ \isavar{{\isasymGamma}}\ \isavar{c}}%
}%
\SNIP{Hybrids-Paper-Statements:thm:zz-xwf-prf-empty+1-0}{%
\isakeywordONE{thm}\isamarkupfalse%
\ zz{\isacharunderscore}{\kern0pt}xwf{\isacharunderscore}{\kern0pt}prf{\isacharunderscore}{\kern0pt}empty%
\isanewline%
}%
\SNIP{Hybrids-Paper-Statements:thm:zz-xwf-prf-empty+1-1}{%
\isa{\isaconst{zf{\isacharunderscore}{\kern0pt}syntax}\ \isavar{oprNeg}\ \isavar{oprOr}\ \isavar{oprEq}\ \isavar{oprIn}\ \isavar{oprAll}\ {\isasymLongrightarrow}\ \isaconst{zf{\isacharunderscore}{\kern0pt}syntax{\isachardot}{\kern0pt}zz{\isacharunderscore}{\kern0pt}xwf{\isacharunderscore}{\kern0pt}prf}\ \isavar{oprNeg}\ \isavar{oprOr}\ \isavar{oprEq}\ \isavar{oprIn}\ \isavar{oprAll}\ {\isacharbraceleft}{\kern0pt}{\isacharbraceright}{\kern0pt}\ \isavar{ar}\ {\isacharequal}{\kern0pt}\ \isaconst{zf{\isacharunderscore}{\kern0pt}syntax{\isachardot}{\kern0pt}zz{\isacharunderscore}{\kern0pt}zwf{\isacharunderscore}{\kern0pt}prf}\ \isavar{oprNeg}\ \isavar{oprOr}\ \isavar{oprEq}\ \isavar{oprIn}\ \isavar{oprAll}}%
}%
\SNIP{Hybrids-Paper-Statements:context:prf-cl-struct+1-0}{%
\isakeywordONE{context}\isamarkupfalse%
\ prf{\isacharunderscore}{\kern0pt}cl{\isacharunderscore}{\kern0pt}struct%
}%
\SNIP{Hybrids-Paper-Statements:thm:pr-hyp+1-0}{%
\isakeywordONE{thm}\isamarkupfalse%
\ pr{\isacharunderscore}{\kern0pt}hyp%
\isanewline%
}%
\SNIP{Hybrids-Paper-Statements:thm:pr-hyp+1-1}{%
\isa{{\isasymlbrakk}\isaconst{prf{\isacharunderscore}{\kern0pt}cl{\isacharunderscore}{\kern0pt}struct}\ \isavar{wff}\ \isavar{derives}{\isacharsemicolon}{\kern0pt}\ \isavar{wff}\ \isavar{a}{\isasymrbrakk}\ {\isasymLongrightarrow}\ \isavar{derives}\ \isavar{P}\ {\isacharparenleft}{\kern0pt}\isavar{a}\ {\isasymtriangleright}\ \isavar{{\isasymGamma}}{\isacharparenright}{\kern0pt}\ \isavar{a}}%
}%
\SNIP{Hybrids-Paper-Statements:context:prf-derives-subm+1-0}{%
\isakeywordONE{context}\isamarkupfalse%
\ prf{\isacharunderscore}{\kern0pt}derives{\isacharunderscore}{\kern0pt}subm%
}%
\SNIP{Hybrids-Paper-Statements:thm:pr-subs+1-0}{%
\isakeywordONE{thm}\isamarkupfalse%
\ pr{\isacharunderscore}{\kern0pt}subs%
\isanewline%
}%
\SNIP{Hybrids-Paper-Statements:thm:pr-subs+1-1}{%
\isa{{\isasymlbrakk}\isaconst{prf{\isacharunderscore}{\kern0pt}derives{\isacharunderscore}{\kern0pt}subm}\ \isavar{derives}{\isacharsemicolon}{\kern0pt}\ \isavar{P}\ {\isasymC}{\isasymlbrakk}\isavar{H}\ {\isasymturnstile}\ \isavar{c}{\isasymrbrakk}{\isasymrbrakk}\ {\isasymLongrightarrow}\ \isavar{derives}\ \isavar{P}\ {\isacharparenleft}{\kern0pt}\isavar{M}\ {\isasymdownharpoonright}\ \isavar{H}{\isacharparenright}{\kern0pt}\ {\isacharparenleft}{\kern0pt}\isavar{M}\ {\isasymdownharpoonright}\ \isavar{c}{\isacharparenright}{\kern0pt}}%
}%
\SNIP{Hybrids-Paper-Statements:context:prf-derives+3-0}{%
\isakeywordONE{context}\isamarkupfalse%
\ prf{\isacharunderscore}{\kern0pt}derives%
}%
\SNIP{Hybrids-Paper-Statements:thm:entails-provesE+1-0}{%
\isakeywordONE{thm}\isamarkupfalse%
\ entails{\isacharunderscore}{\kern0pt}provesE%
\isanewline%
}%
\SNIP{Hybrids-Paper-Statements:thm:entails-provesE+1-1}{%
\isa{{\isasymlbrakk}\isaconst{prf{\isacharunderscore}{\kern0pt}derives{\isachardot}{\kern0pt}entails}\ \isavar{derives}\ \isavar{{\isasymGamma}}\ \isavar{c}{\isacharsemicolon}{\kern0pt}\ {\isasymAnd}\isabound{P}{\isachardot}{\kern0pt}\ \isaconst{prf{\isacharunderscore}{\kern0pt}derives{\isachardot}{\kern0pt}proves}\ \isavar{derives}\ \isabound{P}\ \isavar{{\isasymGamma}}\ \isavar{c}\ {\isasymLongrightarrow}\ \isavar{p}{\isasymrbrakk}\ {\isasymLongrightarrow}\ \isavar{p}}%
}%
\SNIP{Hybrids-Paper-Statements:context:prf-derives-mono+1-0}{%
\isakeywordONE{context}\isamarkupfalse%
\ prf{\isacharunderscore}{\kern0pt}derives{\isacharunderscore}{\kern0pt}mono%
}%
\SNIP{Hybrids-Paper-Statements:thm:gzre-entails-byI+1-0}{%
\isakeywordONE{thm}\isamarkupfalse%
\ gzre{\isacharunderscore}{\kern0pt}entails{\isacharunderscore}{\kern0pt}byI%
\isanewline%
}%
\SNIP{Hybrids-Paper-Statements:thm:gzre-entails-byI+1-1}{%
\isa{{\isasymlbrakk}\isaconst{prf{\isacharunderscore}{\kern0pt}derives{\isacharunderscore}{\kern0pt}mono}\ \isavar{derives}{\isacharsemicolon}{\kern0pt}\ {\isasymAnd}\isabound{j}{\isachardot}{\kern0pt}\ \isabound{j}\ {\isasymin}\ \isaconst{set}\ \isavar{Js}\ {\isasymLongrightarrow}\ \isaconst{prf{\isacharunderscore}{\kern0pt}derives{\isachardot}{\kern0pt}entails}\ \isavar{derives}\ {\isacharparenleft}{\kern0pt}\isaconst{fst}\ \isabound{j}{\isacharparenright}{\kern0pt}\ {\isacharparenleft}{\kern0pt}\isaconst{snd}\ \isabound{j}{\isacharparenright}{\kern0pt}{\isacharsemicolon}{\kern0pt}\ {\isasymAnd}\isabound{P}{\isachardot}{\kern0pt}\ \isaconst{set}\ \isavar{Js}\ {\isasymsubseteq}\ \isaconst{set}\ \isabound{P}\ {\isasymLongrightarrow}\ \isavar{derives}\ \isabound{P}\ \isavar{{\isasymGamma}}\ \isavar{c}{\isasymrbrakk}\ {\isasymLongrightarrow}\ \isaconst{prf{\isacharunderscore}{\kern0pt}derives{\isachardot}{\kern0pt}entails}\ \isavar{derives}\ \isavar{{\isasymGamma}}\ \isavar{c}}%
}%
\SNIP{Hybrids-Paper-Statements:thm:valid-appendI+1-0}{%
\isakeywordONE{thm}\isamarkupfalse%
\ valid{\isacharunderscore}{\kern0pt}appendI%
\isanewline%
}%
\SNIP{Hybrids-Paper-Statements:thm:valid-appendI+1-1}{%
\isa{{\isasymlbrakk}\isaconst{prf{\isacharunderscore}{\kern0pt}derives{\isacharunderscore}{\kern0pt}mono}\ \isavar{derives}{\isacharsemicolon}{\kern0pt}\ \isaconst{prf{\isacharunderscore}{\kern0pt}derives{\isachardot}{\kern0pt}valid}\ \isavar{derives}\ \isavar{P{\isadigit{1}}{\isachardot}{\kern0pt}{\isadigit{0}}}{\isacharsemicolon}{\kern0pt}\ \isaconst{prf{\isacharunderscore}{\kern0pt}derives{\isachardot}{\kern0pt}valid}\ \isavar{derives}\ \isavar{P{\isadigit{2}}{\isachardot}{\kern0pt}{\isadigit{0}}}{\isasymrbrakk}\ {\isasymLongrightarrow}\ \isaconst{prf{\isacharunderscore}{\kern0pt}derives{\isachardot}{\kern0pt}valid}\ \isavar{derives}\ {\isacharparenleft}{\kern0pt}\isavar{P{\isadigit{1}}{\isachardot}{\kern0pt}{\isadigit{0}}}\ {\isacharat}{\kern0pt}\ \isavar{P{\isadigit{2}}{\isachardot}{\kern0pt}{\isadigit{0}}}{\isacharparenright}{\kern0pt}}%
}%
\SNIP{Hybrids-Paper-Statements:context:rim-kit+3-0}{%
\isakeywordONE{context}\isamarkupfalse%
\ rim{\isacharunderscore}{\kern0pt}kit%
}%
\SNIP{Hybrids-Paper-Statements:thm:rim-allqI+1-0}{%
\isakeywordONE{thm}\isamarkupfalse%
\ rim{\isacharunderscore}{\kern0pt}allqI%
\isanewline%
}%
\SNIP{Hybrids-Paper-Statements:thm:rim-allqI+1-1}{%
\isa{{\isasymlbrakk}\isaconst{rim{\isacharunderscore}{\kern0pt}kit}\ \isavar{W}\ \isavar{HS}\ \isavar{ent}{\isacharsemicolon}{\kern0pt}\ \isavar{ent}\ {\isacharparenleft}{\kern0pt}\isactrlbold v\isactrlsub {\isadigit{0}}\ \isactrlbold N\ {\isasymtriangleright}\ {\isasymupharpoonleft}\isavar{{\isasymGamma}}{\isacharparenright}{\kern0pt}\ \isavar{b}{\isasymrbrakk}\ {\isasymLongrightarrow}\ \isavar{ent}\ \isavar{{\isasymGamma}}\ {\isacharparenleft}{\kern0pt}\isaconst{allq}\ \isavar{b}{\isacharparenright}{\kern0pt}}%
}%
\SNIP{Hybrids-Paper-Statements:thm:rim-cm-jn-rec0+1-0}{%
\isakeywordONE{thm}\isamarkupfalse%
\ rim{\isacharunderscore}{\kern0pt}cm{\isacharunderscore}{\kern0pt}jn{\isacharunderscore}{\kern0pt}rec{\isadigit{0}}%
\isanewline%
}%
\SNIP{Hybrids-Paper-Statements:thm:rim-cm-jn-rec0+1-1}{%
\isa{{\isasymlbrakk}\isaconst{rim{\isacharunderscore}{\kern0pt}kit}\ \isavar{W}\ \isavar{HS}\ \isavar{ent}{\isacharsemicolon}{\kern0pt}\ \isavar{ent}\ \isavar{{\isasymGamma}}\ {\isacharparenleft}{\kern0pt}\isavar{y}\ \isactrlbold N{\isacharparenright}{\kern0pt}{\isacharsemicolon}{\kern0pt}\ \isavar{ent}\ \isavar{{\isasymGamma}}\ {\isacharparenleft}{\kern0pt}\isavar{s}\ \isactrlbold N{\isacharparenright}{\kern0pt}{\isasymrbrakk}\ {\isasymLongrightarrow}\ \isavar{ent}\ \isavar{{\isasymGamma}}\ {\isacharparenleft}{\kern0pt}\isaconst{rga{\isachardot}{\kern0pt}dfJn}\ {\isacharparenleft}{\kern0pt}\isaconst{rga{\isachardot}{\kern0pt}gmkRc}\ {\isacharparenleft}{\kern0pt}\isaconst{rga{\isachardot}{\kern0pt}cmNum}\ \isactrlbold {\isadigit{0}}{\isacharparenright}{\kern0pt}\ \isavar{y}\ \isavar{s}{\isacharparenright}{\kern0pt}\ \isavar{y}{\isacharparenright}{\kern0pt}}%
}%
\SNIP{Hybrids-Paper-Statements:thm:rim-cm-jn-recS+1-0}{%
\isakeywordONE{thm}\isamarkupfalse%
\ rim{\isacharunderscore}{\kern0pt}cm{\isacharunderscore}{\kern0pt}jn{\isacharunderscore}{\kern0pt}recS%
\isanewline%
}%
\SNIP{Hybrids-Paper-Statements:thm:rim-cm-jn-recS+1-1}{%
\isa{{\isasymlbrakk}\isaconst{rim{\isacharunderscore}{\kern0pt}kit}\ \isavar{W}\ \isavar{HS}\ \isavar{ent}{\isacharsemicolon}{\kern0pt}\ \isavar{ent}\ \isavar{{\isasymGamma}}\ {\isacharparenleft}{\kern0pt}\isavar{n}\ \isactrlbold N{\isacharparenright}{\kern0pt}{\isacharsemicolon}{\kern0pt}\ \isavar{ent}\ \isavar{{\isasymGamma}}\ {\isacharparenleft}{\kern0pt}\isavar{y}\ \isactrlbold N{\isacharparenright}{\kern0pt}{\isacharsemicolon}{\kern0pt}\ \isavar{ent}\ \isavar{{\isasymGamma}}\ {\isacharparenleft}{\kern0pt}\isavar{s}\ \isactrlbold N{\isacharparenright}{\kern0pt}{\isasymrbrakk}\ {\isasymLongrightarrow}\ \isavar{ent}\ \isavar{{\isasymGamma}}\ {\isacharparenleft}{\kern0pt}\isaconst{rga{\isachardot}{\kern0pt}dfJn}\ {\isacharparenleft}{\kern0pt}\isaconst{rga{\isachardot}{\kern0pt}gmkRc}\ {\isacharparenleft}{\kern0pt}\isaconst{rga{\isachardot}{\kern0pt}cmNum}\ {\isacharparenleft}{\kern0pt}\isactrlbold S\ \isavar{n}{\isacharparenright}{\kern0pt}{\isacharparenright}{\kern0pt}\ \isavar{y}\ \isavar{s}{\isacharparenright}{\kern0pt}\ {\isacharparenleft}{\kern0pt}\isaconst{rga{\isachardot}{\kern0pt}cmApp}\ {\isacharparenleft}{\kern0pt}\isaconst{rga{\isachardot}{\kern0pt}cmApp}\ \isavar{s}\ {\isacharparenleft}{\kern0pt}\isaconst{rga{\isachardot}{\kern0pt}cmNum}\ \isavar{n}{\isacharparenright}{\kern0pt}{\isacharparenright}{\kern0pt}\ {\isacharparenleft}{\kern0pt}\isaconst{rga{\isachardot}{\kern0pt}gmkRc}\ {\isacharparenleft}{\kern0pt}\isaconst{rga{\isachardot}{\kern0pt}cmNum}\ \isavar{n}{\isacharparenright}{\kern0pt}\ \isavar{y}\ \isavar{s}{\isacharparenright}{\kern0pt}{\isacharparenright}{\kern0pt}{\isacharparenright}{\kern0pt}}%
}%
\SNIP{Hybrids-Paper-Statements:thm:rim-cm-jn-recv+1-0}{%
\isakeywordONE{thm}\isamarkupfalse%
\ rim{\isacharunderscore}{\kern0pt}cm{\isacharunderscore}{\kern0pt}jn{\isacharunderscore}{\kern0pt}recv%
\isanewline%
}%
\SNIP{Hybrids-Paper-Statements:thm:rim-cm-jn-recv+1-1}{%
\isa{{\isasymlbrakk}\isaconst{rim{\isacharunderscore}{\kern0pt}kit}\ \isavar{W}\ \isavar{HS}\ \isavar{ent}{\isacharsemicolon}{\kern0pt}\ \isavar{ent}\ \isavar{{\isasymGamma}}\ {\isacharparenleft}{\kern0pt}\isaconst{rga{\isachardot}{\kern0pt}cmVal}\ \isavar{x}\ \isavar{n}{\isacharparenright}{\kern0pt}{\isacharsemicolon}{\kern0pt}\ \isavar{ent}\ \isavar{{\isasymGamma}}\ {\isacharparenleft}{\kern0pt}\isavar{x}\ \isactrlbold N{\isacharparenright}{\kern0pt}{\isacharsemicolon}{\kern0pt}\ \isavar{ent}\ \isavar{{\isasymGamma}}\ {\isacharparenleft}{\kern0pt}\isavar{n}\ \isactrlbold N{\isacharparenright}{\kern0pt}{\isacharsemicolon}{\kern0pt}\ \isavar{ent}\ \isavar{{\isasymGamma}}\ {\isacharparenleft}{\kern0pt}\isavar{y}\ \isactrlbold N{\isacharparenright}{\kern0pt}{\isacharsemicolon}{\kern0pt}\ \isavar{ent}\ \isavar{{\isasymGamma}}\ {\isacharparenleft}{\kern0pt}\isavar{s}\ \isactrlbold N{\isacharparenright}{\kern0pt}{\isasymrbrakk}\ {\isasymLongrightarrow}\ \isavar{ent}\ \isavar{{\isasymGamma}}\ {\isacharparenleft}{\kern0pt}\isaconst{rga{\isachardot}{\kern0pt}dfJn}\ {\isacharparenleft}{\kern0pt}\isaconst{rga{\isachardot}{\kern0pt}gmkRc}\ \isavar{x}\ \isavar{y}\ \isavar{s}{\isacharparenright}{\kern0pt}\ {\isacharparenleft}{\kern0pt}\isaconst{rga{\isachardot}{\kern0pt}gmkRc}\ {\isacharparenleft}{\kern0pt}\isaconst{rga{\isachardot}{\kern0pt}cmNum}\ \isavar{n}{\isacharparenright}{\kern0pt}\ \isavar{y}\ \isavar{s}{\isacharparenright}{\kern0pt}{\isacharparenright}{\kern0pt}}%
}%
\SNIP{Hybrids-Paper-Statements:thm:rim-cm-val-num+1-0}{%
\isakeywordONE{thm}\isamarkupfalse%
\ rim{\isacharunderscore}{\kern0pt}cm{\isacharunderscore}{\kern0pt}val{\isacharunderscore}{\kern0pt}num%
\isanewline%
}%
\SNIP{Hybrids-Paper-Statements:thm:rim-cm-val-num+1-1}{%
\isa{{\isasymlbrakk}\isaconst{rim{\isacharunderscore}{\kern0pt}kit}\ \isavar{W}\ \isavar{HS}\ \isavar{ent}{\isacharsemicolon}{\kern0pt}\ \isavar{ent}\ \isavar{{\isasymGamma}}\ {\isacharparenleft}{\kern0pt}\isavar{n}\ \isactrlbold N{\isacharparenright}{\kern0pt}{\isasymrbrakk}\ {\isasymLongrightarrow}\ \isavar{ent}\ \isavar{{\isasymGamma}}\ {\isacharparenleft}{\kern0pt}\isaconst{rga{\isachardot}{\kern0pt}cmVal}\ {\isacharparenleft}{\kern0pt}\isaconst{rga{\isachardot}{\kern0pt}cmNum}\ \isavar{n}{\isacharparenright}{\kern0pt}\ \isavar{n}{\isacharparenright}{\kern0pt}}%
}%
\SNIP{Hybrids-Paper-Statements:thm:rim-cm-val-suc+1-0}{%
\isakeywordONE{thm}\isamarkupfalse%
\ rim{\isacharunderscore}{\kern0pt}cm{\isacharunderscore}{\kern0pt}val{\isacharunderscore}{\kern0pt}suc%
\isanewline%
}%
\SNIP{Hybrids-Paper-Statements:thm:rim-cm-val-suc+1-1}{%
\isa{{\isasymlbrakk}\isaconst{rim{\isacharunderscore}{\kern0pt}kit}\ \isavar{W}\ \isavar{HS}\ \isavar{ent}{\isacharsemicolon}{\kern0pt}\ \isavar{ent}\ \isavar{{\isasymGamma}}\ {\isacharparenleft}{\kern0pt}\isavar{a}\ \isactrlbold N{\isacharparenright}{\kern0pt}{\isacharsemicolon}{\kern0pt}\ \isavar{ent}\ \isavar{{\isasymGamma}}\ {\isacharparenleft}{\kern0pt}\isavar{n}\ \isactrlbold N{\isacharparenright}{\kern0pt}{\isacharsemicolon}{\kern0pt}\ \isavar{ent}\ \isavar{{\isasymGamma}}\ {\isacharparenleft}{\kern0pt}\isaconst{rga{\isachardot}{\kern0pt}cmVal}\ \isavar{a}\ \isavar{n}{\isacharparenright}{\kern0pt}{\isasymrbrakk}\ {\isasymLongrightarrow}\ \isavar{ent}\ \isavar{{\isasymGamma}}\ {\isacharparenleft}{\kern0pt}\isaconst{rga{\isachardot}{\kern0pt}cmVal}\ {\isacharparenleft}{\kern0pt}\isaconst{rga{\isachardot}{\kern0pt}cmApp}\ \isaconst{rga{\isachardot}{\kern0pt}cmSuc}\ \isavar{a}{\isacharparenright}{\kern0pt}\ {\isacharparenleft}{\kern0pt}\isactrlbold S\ \isavar{n}{\isacharparenright}{\kern0pt}{\isacharparenright}{\kern0pt}}%
}%
\SNIP{Hybrids-Paper-Statements:thm:rim-cut-list+1-0}{%
\isakeywordONE{thm}\isamarkupfalse%
\ rim{\isacharunderscore}{\kern0pt}cut{\isacharunderscore}{\kern0pt}list%
\isanewline%
}%
\SNIP{Hybrids-Paper-Statements:thm:rim-cut-list+1-1}{%
\isa{{\isasymlbrakk}\isaconst{rim{\isacharunderscore}{\kern0pt}kit}\ \isavar{W}\ \isavar{HS}\ \isavar{ent}{\isacharsemicolon}{\kern0pt}\ \isavar{ent}\ {\isacharparenleft}{\kern0pt}\isaconst{fset{\isacharunderscore}{\kern0pt}of{\isacharunderscore}{\kern0pt}list}\ \isavar{as}\ {\isacharbar}{\kern0pt}{\isasymunion}{\isacharbar}{\kern0pt}\ \isavar{{\isasymGamma}}{\isacharparenright}{\kern0pt}\ \isavar{c}{\isacharsemicolon}{\kern0pt}\ {\isasymAnd}\isabound{a}{\isachardot}{\kern0pt}\ \isabound{a}\ {\isasymin}\ \isaconst{set}\ \isavar{as}\ {\isasymLongrightarrow}\ \isavar{ent}\ \isavar{{\isasymGamma}}\ \isabound{a}{\isasymrbrakk}\ {\isasymLongrightarrow}\ \isavar{ent}\ \isavar{{\isasymGamma}}\ \isavar{c}}%
}%
\SNIP{Hybrids-Paper-Statements:thm:rim-df-jn-P0+1-0}{%
\isakeywordONE{thm}\isamarkupfalse%
\ rim{\isacharunderscore}{\kern0pt}df{\isacharunderscore}{\kern0pt}jn{\isacharunderscore}{\kern0pt}P{\isadigit{0}}%
\isanewline%
}%
\SNIP{Hybrids-Paper-Statements:thm:rim-df-jn-P0+1-1}{%
\isa{{\isasymlbrakk}\isaconst{rim{\isacharunderscore}{\kern0pt}kit}\ \isavar{W}\ \isavar{HS}\ \isavar{ent}{\isacharsemicolon}{\kern0pt}\ \isavar{ent}\ \isavar{{\isasymGamma}}\ {\isacharparenleft}{\kern0pt}\isaconst{rga{\isachardot}{\kern0pt}dfJn}\ \isavar{x}\ \isavar{x{\isacharprime}{\kern0pt}}{\isacharparenright}{\kern0pt}{\isacharsemicolon}{\kern0pt}\ \isavar{ent}\ \isavar{{\isasymGamma}}\ {\isacharparenleft}{\kern0pt}\isavar{x}\ \isactrlbold N{\isacharparenright}{\kern0pt}{\isacharsemicolon}{\kern0pt}\ \isavar{ent}\ \isavar{{\isasymGamma}}\ {\isacharparenleft}{\kern0pt}\isavar{x{\isacharprime}{\kern0pt}}\ \isactrlbold N{\isacharparenright}{\kern0pt}{\isasymrbrakk}\ {\isasymLongrightarrow}\ \isavar{ent}\ \isavar{{\isasymGamma}}\ {\isacharparenleft}{\kern0pt}\isaconst{rga{\isachardot}{\kern0pt}dfJn}\ {\isacharparenleft}{\kern0pt}\isaconst{rga{\isachardot}{\kern0pt}dfP{\isadigit{0}}}\ \isavar{x}{\isacharparenright}{\kern0pt}\ {\isacharparenleft}{\kern0pt}\isaconst{rga{\isachardot}{\kern0pt}dfP{\isadigit{0}}}\ \isavar{x{\isacharprime}{\kern0pt}}{\isacharparenright}{\kern0pt}{\isacharparenright}{\kern0pt}}%
}%
\SNIP{Hybrids-Paper-Statements:thm:rim-df-jn-P1+1-0}{%
\isakeywordONE{thm}\isamarkupfalse%
\ rim{\isacharunderscore}{\kern0pt}df{\isacharunderscore}{\kern0pt}jn{\isacharunderscore}{\kern0pt}P{\isadigit{1}}%
\isanewline%
}%
\SNIP{Hybrids-Paper-Statements:thm:rim-df-jn-P1+1-1}{%
\isa{{\isasymlbrakk}\isaconst{rim{\isacharunderscore}{\kern0pt}kit}\ \isavar{W}\ \isavar{HS}\ \isavar{ent}{\isacharsemicolon}{\kern0pt}\ \isavar{ent}\ \isavar{{\isasymGamma}}\ {\isacharparenleft}{\kern0pt}\isaconst{rga{\isachardot}{\kern0pt}dfJn}\ \isavar{x}\ \isavar{x{\isacharprime}{\kern0pt}}{\isacharparenright}{\kern0pt}{\isacharsemicolon}{\kern0pt}\ \isavar{ent}\ \isavar{{\isasymGamma}}\ {\isacharparenleft}{\kern0pt}\isavar{x}\ \isactrlbold N{\isacharparenright}{\kern0pt}{\isacharsemicolon}{\kern0pt}\ \isavar{ent}\ \isavar{{\isasymGamma}}\ {\isacharparenleft}{\kern0pt}\isavar{x{\isacharprime}{\kern0pt}}\ \isactrlbold N{\isacharparenright}{\kern0pt}{\isasymrbrakk}\ {\isasymLongrightarrow}\ \isavar{ent}\ \isavar{{\isasymGamma}}\ {\isacharparenleft}{\kern0pt}\isaconst{rga{\isachardot}{\kern0pt}dfJn}\ {\isacharparenleft}{\kern0pt}\isaconst{rga{\isachardot}{\kern0pt}dfP{\isadigit{1}}}\ \isavar{x}{\isacharparenright}{\kern0pt}\ {\isacharparenleft}{\kern0pt}\isaconst{rga{\isachardot}{\kern0pt}dfP{\isadigit{1}}}\ \isavar{x{\isacharprime}{\kern0pt}}{\isacharparenright}{\kern0pt}{\isacharparenright}{\kern0pt}}%
}%
\SNIP{Hybrids-Paper-Statements:thm:rim-df-jn-app+1-0}{%
\isakeywordONE{thm}\isamarkupfalse%
\ rim{\isacharunderscore}{\kern0pt}df{\isacharunderscore}{\kern0pt}jn{\isacharunderscore}{\kern0pt}app%
\isanewline%
}%
\SNIP{Hybrids-Paper-Statements:thm:rim-df-jn-app+1-1}{%
\isa{{\isasymlbrakk}\isaconst{rim{\isacharunderscore}{\kern0pt}kit}\ \isavar{W}\ \isavar{HS}\ \isavar{ent}{\isacharsemicolon}{\kern0pt}\ \isavar{ent}\ \isavar{{\isasymGamma}}\ {\isacharparenleft}{\kern0pt}\isaconst{rga{\isachardot}{\kern0pt}dfJn}\ \isavar{c}\ \isavar{d}{\isacharparenright}{\kern0pt}{\isacharsemicolon}{\kern0pt}\ \isavar{ent}\ \isavar{{\isasymGamma}}\ {\isacharparenleft}{\kern0pt}\isavar{c}\ \isactrlbold N{\isacharparenright}{\kern0pt}{\isacharsemicolon}{\kern0pt}\ \isavar{ent}\ \isavar{{\isasymGamma}}\ {\isacharparenleft}{\kern0pt}\isavar{d}\ \isactrlbold N{\isacharparenright}{\kern0pt}{\isacharsemicolon}{\kern0pt}\ \isavar{ent}\ \isavar{{\isasymGamma}}\ {\isacharparenleft}{\kern0pt}\isavar{a}\ \isactrlbold N{\isacharparenright}{\kern0pt}{\isasymrbrakk}\ {\isasymLongrightarrow}\ \isavar{ent}\ \isavar{{\isasymGamma}}\ {\isacharparenleft}{\kern0pt}\isaconst{rga{\isachardot}{\kern0pt}dfJn}\ {\isacharparenleft}{\kern0pt}\isaconst{rga{\isachardot}{\kern0pt}cmApp}\ \isavar{c}\ \isavar{a}{\isacharparenright}{\kern0pt}\ {\isacharparenleft}{\kern0pt}\isaconst{rga{\isachardot}{\kern0pt}cmApp}\ \isavar{d}\ \isavar{a}{\isacharparenright}{\kern0pt}{\isacharparenright}{\kern0pt}}%
}%
\SNIP{Hybrids-Paper-Statements:thm:rim-df-jn-refl+1-0}{%
\isakeywordONE{thm}\isamarkupfalse%
\ rim{\isacharunderscore}{\kern0pt}df{\isacharunderscore}{\kern0pt}jn{\isacharunderscore}{\kern0pt}refl%
\isanewline%
}%
\SNIP{Hybrids-Paper-Statements:thm:rim-df-jn-refl+1-1}{%
\isa{{\isasymlbrakk}\isaconst{rim{\isacharunderscore}{\kern0pt}kit}\ \isavar{W}\ \isavar{HS}\ \isavar{ent}{\isacharsemicolon}{\kern0pt}\ \isavar{ent}\ \isavar{{\isasymGamma}}\ {\isacharparenleft}{\kern0pt}\isavar{y}\ \isactrlbold N{\isacharparenright}{\kern0pt}{\isasymrbrakk}\ {\isasymLongrightarrow}\ \isavar{ent}\ \isavar{{\isasymGamma}}\ {\isacharparenleft}{\kern0pt}\isaconst{rga{\isachardot}{\kern0pt}dfJn}\ \isavar{y}\ \isavar{y}{\isacharparenright}{\kern0pt}}%
}%
\SNIP{Hybrids-Paper-Statements:thm:rim-df-jn-trans+1-0}{%
\isakeywordONE{thm}\isamarkupfalse%
\ rim{\isacharunderscore}{\kern0pt}df{\isacharunderscore}{\kern0pt}jn{\isacharunderscore}{\kern0pt}trans%
\isanewline%
}%
\SNIP{Hybrids-Paper-Statements:thm:rim-df-jn-trans+1-1}{%
\isa{{\isasymlbrakk}\isaconst{rim{\isacharunderscore}{\kern0pt}kit}\ \isavar{W}\ \isavar{HS}\ \isavar{ent}{\isacharsemicolon}{\kern0pt}\ \isavar{ent}\ \isavar{{\isasymGamma}}\ {\isacharparenleft}{\kern0pt}\isaconst{rga{\isachardot}{\kern0pt}dfJn}\ \isavar{a}\ \isavar{b}{\isacharparenright}{\kern0pt}{\isacharsemicolon}{\kern0pt}\ \isavar{ent}\ \isavar{{\isasymGamma}}\ {\isacharparenleft}{\kern0pt}\isaconst{rga{\isachardot}{\kern0pt}dfJn}\ \isavar{b}\ \isavar{c}{\isacharparenright}{\kern0pt}{\isacharsemicolon}{\kern0pt}\ \isavar{ent}\ \isavar{{\isasymGamma}}\ {\isacharparenleft}{\kern0pt}\isavar{a}\ \isactrlbold N{\isacharparenright}{\kern0pt}{\isacharsemicolon}{\kern0pt}\ \isavar{ent}\ \isavar{{\isasymGamma}}\ {\isacharparenleft}{\kern0pt}\isavar{b}\ \isactrlbold N{\isacharparenright}{\kern0pt}{\isacharsemicolon}{\kern0pt}\ \isavar{ent}\ \isavar{{\isasymGamma}}\ {\isacharparenleft}{\kern0pt}\isavar{c}\ \isactrlbold N{\isacharparenright}{\kern0pt}{\isasymrbrakk}\ {\isasymLongrightarrow}\ \isavar{ent}\ \isavar{{\isasymGamma}}\ {\isacharparenleft}{\kern0pt}\isaconst{rga{\isachardot}{\kern0pt}dfJn}\ \isavar{a}\ \isavar{c}{\isacharparenright}{\kern0pt}}%
}%
\SNIP{Hybrids-Paper-Statements:thm:rim-df-jn-val+1-0}{%
\isakeywordONE{thm}\isamarkupfalse%
\ rim{\isacharunderscore}{\kern0pt}df{\isacharunderscore}{\kern0pt}jn{\isacharunderscore}{\kern0pt}val%
\isanewline%
}%
\SNIP{Hybrids-Paper-Statements:thm:rim-df-jn-val+1-1}{%
\isa{{\isasymlbrakk}\isaconst{rim{\isacharunderscore}{\kern0pt}kit}\ \isavar{W}\ \isavar{HS}\ \isavar{ent}{\isacharsemicolon}{\kern0pt}\ \isavar{ent}\ \isavar{{\isasymGamma}}\ {\isacharparenleft}{\kern0pt}\isaconst{rga{\isachardot}{\kern0pt}dfJn}\ \isavar{c}\ \isavar{d}{\isacharparenright}{\kern0pt}{\isacharsemicolon}{\kern0pt}\ \isavar{ent}\ \isavar{{\isasymGamma}}\ {\isacharparenleft}{\kern0pt}\isaconst{rga{\isachardot}{\kern0pt}cmVal}\ \isavar{d}\ \isavar{v}{\isacharparenright}{\kern0pt}{\isacharsemicolon}{\kern0pt}\ \isavar{ent}\ \isavar{{\isasymGamma}}\ {\isacharparenleft}{\kern0pt}\isavar{c}\ \isactrlbold N{\isacharparenright}{\kern0pt}{\isacharsemicolon}{\kern0pt}\ \isavar{ent}\ \isavar{{\isasymGamma}}\ {\isacharparenleft}{\kern0pt}\isavar{d}\ \isactrlbold N{\isacharparenright}{\kern0pt}{\isacharsemicolon}{\kern0pt}\ \isavar{ent}\ \isavar{{\isasymGamma}}\ {\isacharparenleft}{\kern0pt}\isavar{v}\ \isactrlbold N{\isacharparenright}{\kern0pt}{\isasymrbrakk}\ {\isasymLongrightarrow}\ \isavar{ent}\ \isavar{{\isasymGamma}}\ {\isacharparenleft}{\kern0pt}\isaconst{rga{\isachardot}{\kern0pt}cmVal}\ \isavar{c}\ \isavar{v}{\isacharparenright}{\kern0pt}}%
}%
\SNIP{Hybrids-Paper-Statements:thm:rim-df-perN-I+1-0}{%
\isakeywordONE{thm}\isamarkupfalse%
\ rim{\isacharunderscore}{\kern0pt}df{\isacharunderscore}{\kern0pt}perN{\isacharunderscore}{\kern0pt}I%
\isanewline%
}%
\SNIP{Hybrids-Paper-Statements:thm:rim-df-perN-I+1-1}{%
\isa{{\isasymlbrakk}\isaconst{rim{\isacharunderscore}{\kern0pt}kit}\ \isavar{W}\ \isavar{HS}\ \isavar{ent}{\isacharsemicolon}{\kern0pt}\ \isavar{ent}\ \isavar{{\isasymGamma}}\ {\isacharparenleft}{\kern0pt}\isaconst{rga{\isachardot}{\kern0pt}cmVal}\ \isavar{x}\ \isavar{n}{\isacharparenright}{\kern0pt}{\isacharsemicolon}{\kern0pt}\ \isavar{ent}\ \isavar{{\isasymGamma}}\ {\isacharparenleft}{\kern0pt}\isaconst{rga{\isachardot}{\kern0pt}cmVal}\ \isavar{y}\ \isavar{n}{\isacharparenright}{\kern0pt}{\isacharsemicolon}{\kern0pt}\ \isavar{ent}\ \isavar{{\isasymGamma}}\ {\isacharparenleft}{\kern0pt}\isavar{n}\ \isactrlbold N{\isacharparenright}{\kern0pt}{\isasymrbrakk}\ {\isasymLongrightarrow}\ \isavar{ent}\ \isavar{{\isasymGamma}}\ {\isacharparenleft}{\kern0pt}\isaconst{rga{\isachardot}{\kern0pt}dper}\ \isaconst{DN}\ \isavar{x}\ \isavar{y}{\isacharparenright}{\kern0pt}}%
}%
\SNIP{Hybrids-Paper-Statements:thm:rim-df-sat+1-0}{%
\isakeywordONE{thm}\isamarkupfalse%
\ rim{\isacharunderscore}{\kern0pt}df{\isacharunderscore}{\kern0pt}sat%
\isanewline%
}%
\SNIP{Hybrids-Paper-Statements:thm:rim-df-sat+1-1}{%
\isa{{\isasymlbrakk}\isaconst{rim{\isacharunderscore}{\kern0pt}kit}\ \isavar{W}\ \isavar{HS}\ \isavar{ent}{\isacharsemicolon}{\kern0pt}\ \isavar{ent}\ \isavar{{\isasymGamma}}\ {\isacharparenleft}{\kern0pt}\isaconst{rga{\isachardot}{\kern0pt}dfJn}\ \isavar{x}\ \isavar{x{\isacharprime}{\kern0pt}}{\isacharparenright}{\kern0pt}{\isacharsemicolon}{\kern0pt}\ \isavar{ent}\ \isavar{{\isasymGamma}}\ {\isacharparenleft}{\kern0pt}\isaconst{rga{\isachardot}{\kern0pt}dfJn}\ \isavar{y}\ \isavar{y{\isacharprime}{\kern0pt}}{\isacharparenright}{\kern0pt}{\isacharsemicolon}{\kern0pt}\ \isavar{ent}\ \isavar{{\isasymGamma}}\ {\isacharparenleft}{\kern0pt}\isaconst{rga{\isachardot}{\kern0pt}dper}\ \isaconst{DN}\ \isavar{x{\isacharprime}{\kern0pt}}\ \isavar{y{\isacharprime}{\kern0pt}}{\isacharparenright}{\kern0pt}{\isacharsemicolon}{\kern0pt}\ \isavar{ent}\ \isavar{{\isasymGamma}}\ {\isacharparenleft}{\kern0pt}\isavar{x}\ \isactrlbold N{\isacharparenright}{\kern0pt}{\isacharsemicolon}{\kern0pt}\ \isavar{ent}\ \isavar{{\isasymGamma}}\ {\isacharparenleft}{\kern0pt}\isavar{y}\ \isactrlbold N{\isacharparenright}{\kern0pt}{\isacharsemicolon}{\kern0pt}\ \isavar{ent}\ \isavar{{\isasymGamma}}\ {\isacharparenleft}{\kern0pt}\isavar{x{\isacharprime}{\kern0pt}}\ \isactrlbold N{\isacharparenright}{\kern0pt}{\isacharsemicolon}{\kern0pt}\ \isavar{ent}\ \isavar{{\isasymGamma}}\ {\isacharparenleft}{\kern0pt}\isavar{y{\isacharprime}{\kern0pt}}\ \isactrlbold N{\isacharparenright}{\kern0pt}{\isasymrbrakk}\ {\isasymLongrightarrow}\ \isavar{ent}\ \isavar{{\isasymGamma}}\ {\isacharparenleft}{\kern0pt}\isaconst{rga{\isachardot}{\kern0pt}dper}\ \isaconst{DN}\ \isavar{x}\ \isavar{y}{\isacharparenright}{\kern0pt}}%
}%
\SNIP{Hybrids-Paper-Statements:thm:rim-df-sym+1-0}{%
\isakeywordONE{thm}\isamarkupfalse%
\ rim{\isacharunderscore}{\kern0pt}df{\isacharunderscore}{\kern0pt}sym%
\isanewline%
}%
\SNIP{Hybrids-Paper-Statements:thm:rim-df-sym+1-1}{%
\isa{{\isasymlbrakk}\isaconst{rim{\isacharunderscore}{\kern0pt}kit}\ \isavar{W}\ \isavar{HS}\ \isavar{ent}{\isacharsemicolon}{\kern0pt}\ \isavar{ent}\ \isavar{{\isasymGamma}}\ {\isacharparenleft}{\kern0pt}\isaconst{rga{\isachardot}{\kern0pt}dper}\ \isaconst{DN}\ \isavar{x}\ \isavar{y}{\isacharparenright}{\kern0pt}{\isacharsemicolon}{\kern0pt}\ \isavar{ent}\ \isavar{{\isasymGamma}}\ {\isacharparenleft}{\kern0pt}\isavar{x}\ \isactrlbold N{\isacharparenright}{\kern0pt}{\isacharsemicolon}{\kern0pt}\ \isavar{ent}\ \isavar{{\isasymGamma}}\ {\isacharparenleft}{\kern0pt}\isavar{y}\ \isactrlbold N{\isacharparenright}{\kern0pt}{\isasymrbrakk}\ {\isasymLongrightarrow}\ \isavar{ent}\ \isavar{{\isasymGamma}}\ {\isacharparenleft}{\kern0pt}\isaconst{rga{\isachardot}{\kern0pt}dper}\ \isaconst{DN}\ \isavar{y}\ \isavar{x}{\isacharparenright}{\kern0pt}}%
}%
\SNIP{Hybrids-Paper-Statements:thm:rim-df-trans+1-0}{%
\isakeywordONE{thm}\isamarkupfalse%
\ rim{\isacharunderscore}{\kern0pt}df{\isacharunderscore}{\kern0pt}trans%
\isanewline%
}%
\SNIP{Hybrids-Paper-Statements:thm:rim-df-trans+1-1}{%
\isa{{\isasymlbrakk}\isaconst{rim{\isacharunderscore}{\kern0pt}kit}\ \isavar{W}\ \isavar{HS}\ \isavar{ent}{\isacharsemicolon}{\kern0pt}\ \isavar{ent}\ \isavar{{\isasymGamma}}\ {\isacharparenleft}{\kern0pt}\isaconst{rga{\isachardot}{\kern0pt}dper}\ \isaconst{DN}\ \isavar{x}\ \isavar{y}{\isacharparenright}{\kern0pt}{\isacharsemicolon}{\kern0pt}\ \isavar{ent}\ \isavar{{\isasymGamma}}\ {\isacharparenleft}{\kern0pt}\isaconst{rga{\isachardot}{\kern0pt}dper}\ \isaconst{DN}\ \isavar{y}\ \isavar{z}{\isacharparenright}{\kern0pt}{\isacharsemicolon}{\kern0pt}\ \isavar{ent}\ \isavar{{\isasymGamma}}\ {\isacharparenleft}{\kern0pt}\isavar{x}\ \isactrlbold N{\isacharparenright}{\kern0pt}{\isacharsemicolon}{\kern0pt}\ \isavar{ent}\ \isavar{{\isasymGamma}}\ {\isacharparenleft}{\kern0pt}\isavar{y}\ \isactrlbold N{\isacharparenright}{\kern0pt}{\isacharsemicolon}{\kern0pt}\ \isavar{ent}\ \isavar{{\isasymGamma}}\ {\isacharparenleft}{\kern0pt}\isavar{z}\ \isactrlbold N{\isacharparenright}{\kern0pt}{\isasymrbrakk}\ {\isasymLongrightarrow}\ \isavar{ent}\ \isavar{{\isasymGamma}}\ {\isacharparenleft}{\kern0pt}\isaconst{rga{\isachardot}{\kern0pt}dper}\ \isaconst{DN}\ \isavar{x}\ \isavar{z}{\isacharparenright}{\kern0pt}}%
}%
\SNIP{Hybrids-Paper-Statements:thm:rim-envN-L+1-0}{%
\isakeywordONE{thm}\isamarkupfalse%
\ rim{\isacharunderscore}{\kern0pt}envN{\isacharunderscore}{\kern0pt}L%
\isanewline%
}%
\SNIP{Hybrids-Paper-Statements:thm:rim-envN-L+1-1}{%
\isa{{\isasymlbrakk}\isaconst{rim{\isacharunderscore}{\kern0pt}kit}\ \isavar{W}\ \isavar{HS}\ \isavar{ent}{\isacharsemicolon}{\kern0pt}\ {\isasymAnd}\isabound{{\isasymphi}}{\isachardot}{\kern0pt}\ \isavar{ent}\ \isavar{{\isasymGamma}}\ \isabound{{\isasymphi}}\ {\isasymLongrightarrow}\ \isavar{ent}\ \isavar{{\isasymDelta}}\ {\isacharparenleft}{\kern0pt}\isaconst{lift}\ {\isadigit{0}}\ \isavar{k}\ \isabound{{\isasymphi}}{\isacharparenright}{\kern0pt}{\isacharsemicolon}{\kern0pt}\ \isaconst{rim{\isacharunderscore}{\kern0pt}kit{\isachardot}{\kern0pt}rim{\isacharunderscore}{\kern0pt}envN}\ \isavar{ent}\ \isavar{{\isasymGamma}}\ \isavar{{\isasymrho}}{\isasymrbrakk}\ {\isasymLongrightarrow}\ \isaconst{rim{\isacharunderscore}{\kern0pt}kit{\isachardot}{\kern0pt}rim{\isacharunderscore}{\kern0pt}envN}\ \isavar{ent}\ \isavar{{\isasymDelta}}\ {\isacharparenleft}{\kern0pt}\isaconst{map}\ {\isacharparenleft}{\kern0pt}\isaconst{lift}\ {\isadigit{0}}\ \isavar{k}{\isacharparenright}{\kern0pt}\ \isavar{{\isasymrho}}{\isacharparenright}{\kern0pt}}%
}%
\SNIP{Hybrids-Paper-Statements:thm:rim-exqE+1-0}{%
\isakeywordONE{thm}\isamarkupfalse%
\ rim{\isacharunderscore}{\kern0pt}exqE%
\isanewline%
}%
\SNIP{Hybrids-Paper-Statements:thm:rim-exqE+1-1}{%
\isa{{\isasymlbrakk}\isaconst{rim{\isacharunderscore}{\kern0pt}kit}\ \isavar{W}\ \isavar{HS}\ \isavar{ent}{\isacharsemicolon}{\kern0pt}\ \isavar{ent}\ \isavar{{\isasymGamma}}\ {\isacharparenleft}{\kern0pt}\isaconst{exq}\ \isavar{D}{\isacharparenright}{\kern0pt}{\isacharsemicolon}{\kern0pt}\ \isavar{ent}\ {\isacharparenleft}{\kern0pt}\isavar{D}\ {\isasymtriangleright}\ \isactrlbold v\isactrlsub {\isadigit{0}}\ \isactrlbold N\ {\isasymtriangleright}\ {\isasymupharpoonleft}\isavar{{\isasymGamma}}{\isacharparenright}{\kern0pt}\ {\isacharparenleft}{\kern0pt}{\isasymupharpoonleft}\isavar{c}{\isacharparenright}{\kern0pt}{\isasymrbrakk}\ {\isasymLongrightarrow}\ \isavar{ent}\ \isavar{{\isasymGamma}}\ \isavar{c}}%
}%
\SNIP{Hybrids-Paper-Statements:thm:rim-gmk-beta+1-0}{%
\isakeywordONE{thm}\isamarkupfalse%
\ rim{\isacharunderscore}{\kern0pt}gmk{\isacharunderscore}{\kern0pt}beta%
\isanewline%
}%
\SNIP{Hybrids-Paper-Statements:thm:rim-gmk-beta+1-1}{%
\isa{{\isasymlbrakk}\isaconst{rim{\isacharunderscore}{\kern0pt}kit}\ \isavar{W}\ \isavar{HS}\ \isavar{ent}{\isacharsemicolon}{\kern0pt}\ {\isasymforall}\isabound{e}{\isasymin}\isaconst{set}\ \isavar{{\isasymrho}}{\isachardot}{\kern0pt}\ \isavar{ent}\ \isavar{{\isasymGamma}}\ {\isacharparenleft}{\kern0pt}\isabound{e}\ \isactrlbold N{\isacharparenright}{\kern0pt}{\isacharsemicolon}{\kern0pt}\ \isavar{ent}\ \isavar{{\isasymGamma}}\ {\isacharparenleft}{\kern0pt}\isavar{a}\ \isactrlbold N{\isacharparenright}{\kern0pt}{\isasymrbrakk}\ {\isasymLongrightarrow}\ \isavar{ent}\ \isavar{{\isasymGamma}}\ {\isacharparenleft}{\kern0pt}\isaconst{rga{\isachardot}{\kern0pt}dfJn}\ {\isacharparenleft}{\kern0pt}\isaconst{rga{\isachardot}{\kern0pt}cmApp}\ {\isacharparenleft}{\kern0pt}\isaconst{rga{\isachardot}{\kern0pt}gmkC}\ {\isacharparenleft}{\kern0pt}\isaconst{gmsLam}\ \isavar{y}{\isacharparenright}{\kern0pt}\ \isavar{{\isasymrho}}{\isacharparenright}{\kern0pt}\ \isavar{a}{\isacharparenright}{\kern0pt}\ {\isacharparenleft}{\kern0pt}\isaconst{rga{\isachardot}{\kern0pt}gmkC}\ \isavar{y}\ {\isacharparenleft}{\kern0pt}\isavar{a}\ {\isacharhash}{\kern0pt}\ \isavar{{\isasymrho}}{\isacharparenright}{\kern0pt}{\isacharparenright}{\kern0pt}{\isacharparenright}{\kern0pt}}%
}%
\SNIP{Hybrids-Paper-Statements:thm:rim-gmk-beta2+1-0}{%
\isakeywordONE{thm}\isamarkupfalse%
\ rim{\isacharunderscore}{\kern0pt}gmk{\isacharunderscore}{\kern0pt}beta{\isadigit{2}}%
\isanewline%
}%
\SNIP{Hybrids-Paper-Statements:thm:rim-gmk-beta2+1-1}{%
\isa{{\isasymlbrakk}\isaconst{rim{\isacharunderscore}{\kern0pt}kit}\ \isavar{W}\ \isavar{HS}\ \isavar{ent}{\isacharsemicolon}{\kern0pt}\ {\isasymforall}\isabound{e}{\isasymin}\isaconst{set}\ \isavar{{\isasymrho}}{\isachardot}{\kern0pt}\ \isavar{ent}\ \isavar{{\isasymGamma}}\ {\isacharparenleft}{\kern0pt}\isabound{e}\ \isactrlbold N{\isacharparenright}{\kern0pt}{\isacharsemicolon}{\kern0pt}\ \isavar{ent}\ \isavar{{\isasymGamma}}\ {\isacharparenleft}{\kern0pt}\isavar{u}\ \isactrlbold N{\isacharparenright}{\kern0pt}{\isacharsemicolon}{\kern0pt}\ \isavar{ent}\ \isavar{{\isasymGamma}}\ {\isacharparenleft}{\kern0pt}\isavar{v}\ \isactrlbold N{\isacharparenright}{\kern0pt}{\isasymrbrakk}\ {\isasymLongrightarrow}\ \isavar{ent}\ \isavar{{\isasymGamma}}\ {\isacharparenleft}{\kern0pt}\isaconst{rga{\isachardot}{\kern0pt}dfJn}\ {\isacharparenleft}{\kern0pt}\isaconst{rga{\isachardot}{\kern0pt}cmApp}\ {\isacharparenleft}{\kern0pt}\isaconst{rga{\isachardot}{\kern0pt}cmApp}\ {\isacharparenleft}{\kern0pt}\isaconst{rga{\isachardot}{\kern0pt}gmkC}\ {\isacharparenleft}{\kern0pt}\isaconst{gmsLam}\ {\isacharparenleft}{\kern0pt}\isaconst{gmsLam}\ \isavar{z}{\isacharparenright}{\kern0pt}{\isacharparenright}{\kern0pt}\ \isavar{{\isasymrho}}{\isacharparenright}{\kern0pt}\ \isavar{u}{\isacharparenright}{\kern0pt}\ \isavar{v}{\isacharparenright}{\kern0pt}\ {\isacharparenleft}{\kern0pt}\isaconst{rga{\isachardot}{\kern0pt}gmkC}\ \isavar{z}\ {\isacharparenleft}{\kern0pt}\isavar{v}\ {\isacharhash}{\kern0pt}\ \isavar{u}\ {\isacharhash}{\kern0pt}\ \isavar{{\isasymrho}}{\isacharparenright}{\kern0pt}{\isacharparenright}{\kern0pt}{\isacharparenright}{\kern0pt}}%
}%
\SNIP{Hybrids-Paper-Statements:thm:rim-gmk-jn-case0+1-0}{%
\isakeywordONE{thm}\isamarkupfalse%
\ rim{\isacharunderscore}{\kern0pt}gmk{\isacharunderscore}{\kern0pt}jn{\isacharunderscore}{\kern0pt}case{\isadigit{0}}%
\isanewline%
}%
\SNIP{Hybrids-Paper-Statements:thm:rim-gmk-jn-case0+1-1}{%
\isa{{\isasymlbrakk}\isaconst{rim{\isacharunderscore}{\kern0pt}kit}\ \isavar{W}\ \isavar{HS}\ \isavar{ent}{\isacharsemicolon}{\kern0pt}\ {\isasymforall}\isabound{e}{\isasymin}\isaconst{set}\ \isavar{{\isasymrho}}{\isachardot}{\kern0pt}\ \isavar{ent}\ \isavar{{\isasymGamma}}\ {\isacharparenleft}{\kern0pt}\isabound{e}\ \isactrlbold N{\isacharparenright}{\kern0pt}{\isacharsemicolon}{\kern0pt}\ \isavar{ent}\ \isavar{{\isasymGamma}}\ {\isacharparenleft}{\kern0pt}\isaconst{rga{\isachardot}{\kern0pt}cmVal}\ {\isacharparenleft}{\kern0pt}\isaconst{rga{\isachardot}{\kern0pt}dfP{\isadigit{0}}}\ {\isacharparenleft}{\kern0pt}\isaconst{rga{\isachardot}{\kern0pt}gmkC}\ \isavar{w}\ \isavar{{\isasymrho}}{\isacharparenright}{\kern0pt}{\isacharparenright}{\kern0pt}\ \isactrlbold {\isadigit{0}}{\isacharparenright}{\kern0pt}{\isasymrbrakk}\ {\isasymLongrightarrow}\ \isavar{ent}\ \isavar{{\isasymGamma}}\ {\isacharparenleft}{\kern0pt}\isaconst{rga{\isachardot}{\kern0pt}dfJn}\ {\isacharparenleft}{\kern0pt}\isaconst{rga{\isachardot}{\kern0pt}gmkC}\ {\isacharparenleft}{\kern0pt}\isaconst{gmsD}\ \isavar{w}\ \isavar{y}\ \isavar{z}{\isacharparenright}{\kern0pt}\ \isavar{{\isasymrho}}{\isacharparenright}{\kern0pt}\ {\isacharparenleft}{\kern0pt}\isaconst{rga{\isachardot}{\kern0pt}gmkC}\ \isavar{y}\ {\isacharparenleft}{\kern0pt}\isaconst{rga{\isachardot}{\kern0pt}dfP{\isadigit{1}}}\ {\isacharparenleft}{\kern0pt}\isaconst{rga{\isachardot}{\kern0pt}gmkC}\ \isavar{w}\ \isavar{{\isasymrho}}{\isacharparenright}{\kern0pt}\ {\isacharhash}{\kern0pt}\ \isavar{{\isasymrho}}{\isacharparenright}{\kern0pt}{\isacharparenright}{\kern0pt}{\isacharparenright}{\kern0pt}}%
}%
\SNIP{Hybrids-Paper-Statements:thm:rim-gmk-jn-case1+1-0}{%
\isakeywordONE{thm}\isamarkupfalse%
\ rim{\isacharunderscore}{\kern0pt}gmk{\isacharunderscore}{\kern0pt}jn{\isacharunderscore}{\kern0pt}case{\isadigit{1}}%
\isanewline%
}%
\SNIP{Hybrids-Paper-Statements:thm:rim-gmk-jn-case1+1-1}{%
\isa{{\isasymlbrakk}\isaconst{rim{\isacharunderscore}{\kern0pt}kit}\ \isavar{W}\ \isavar{HS}\ \isavar{ent}{\isacharsemicolon}{\kern0pt}\ {\isasymforall}\isabound{e}{\isasymin}\isaconst{set}\ \isavar{{\isasymrho}}{\isachardot}{\kern0pt}\ \isavar{ent}\ \isavar{{\isasymGamma}}\ {\isacharparenleft}{\kern0pt}\isabound{e}\ \isactrlbold N{\isacharparenright}{\kern0pt}{\isacharsemicolon}{\kern0pt}\ \isavar{ent}\ \isavar{{\isasymGamma}}\ {\isacharparenleft}{\kern0pt}\isaconst{rga{\isachardot}{\kern0pt}cmVal}\ {\isacharparenleft}{\kern0pt}\isaconst{rga{\isachardot}{\kern0pt}dfP{\isadigit{0}}}\ {\isacharparenleft}{\kern0pt}\isaconst{rga{\isachardot}{\kern0pt}gmkC}\ \isavar{w}\ \isavar{{\isasymrho}}{\isacharparenright}{\kern0pt}{\isacharparenright}{\kern0pt}\ {\isacharparenleft}{\kern0pt}\isactrlbold S\ \isactrlbold {\isadigit{0}}{\isacharparenright}{\kern0pt}{\isacharparenright}{\kern0pt}{\isasymrbrakk}\ {\isasymLongrightarrow}\ \isavar{ent}\ \isavar{{\isasymGamma}}\ {\isacharparenleft}{\kern0pt}\isaconst{rga{\isachardot}{\kern0pt}dfJn}\ {\isacharparenleft}{\kern0pt}\isaconst{rga{\isachardot}{\kern0pt}gmkC}\ {\isacharparenleft}{\kern0pt}\isaconst{gmsD}\ \isavar{w}\ \isavar{y}\ \isavar{z}{\isacharparenright}{\kern0pt}\ \isavar{{\isasymrho}}{\isacharparenright}{\kern0pt}\ {\isacharparenleft}{\kern0pt}\isaconst{rga{\isachardot}{\kern0pt}gmkC}\ \isavar{z}\ {\isacharparenleft}{\kern0pt}\isaconst{rga{\isachardot}{\kern0pt}dfP{\isadigit{1}}}\ {\isacharparenleft}{\kern0pt}\isaconst{rga{\isachardot}{\kern0pt}gmkC}\ \isavar{w}\ \isavar{{\isasymrho}}{\isacharparenright}{\kern0pt}\ {\isacharhash}{\kern0pt}\ \isavar{{\isasymrho}}{\isacharparenright}{\kern0pt}{\isacharparenright}{\kern0pt}{\isacharparenright}{\kern0pt}}%
}%
\SNIP{Hybrids-Paper-Statements:thm:rim-gmk-jn-finrec+1-0}{%
\isakeywordONE{thm}\isamarkupfalse%
\ rim{\isacharunderscore}{\kern0pt}gmk{\isacharunderscore}{\kern0pt}jn{\isacharunderscore}{\kern0pt}finrec%
\isanewline%
}%
\SNIP{Hybrids-Paper-Statements:thm:rim-gmk-jn-finrec+1-1}{%
\isa{{\isasymlbrakk}\isaconst{rim{\isacharunderscore}{\kern0pt}kit}\ \isavar{W}\ \isavar{HS}\ \isavar{ent}{\isacharsemicolon}{\kern0pt}\ {\isasymforall}\isabound{e}{\isasymin}\isaconst{set}\ \isavar{cs}{\isachardot}{\kern0pt}\ \isavar{ent}\ \isavar{{\isasymGamma}}\ {\isacharparenleft}{\kern0pt}\isabound{e}\ \isactrlbold N{\isacharparenright}{\kern0pt}{\isacharsemicolon}{\kern0pt}\ \isavar{ent}\ \isavar{{\isasymGamma}}\ {\isacharparenleft}{\kern0pt}\isaconst{rga{\isachardot}{\kern0pt}cmVal}\ \isavar{x}\ {\isacharparenleft}{\kern0pt}\isactrlbold n\isavar{m}{\isacharparenright}{\kern0pt}{\isacharparenright}{\kern0pt}{\isacharsemicolon}{\kern0pt}\ \isavar{ent}\ \isavar{{\isasymGamma}}\ {\isacharparenleft}{\kern0pt}\isavar{x}\ \isactrlbold N{\isacharparenright}{\kern0pt}{\isacharsemicolon}{\kern0pt}\ \isavar{m}\ {\isacharless}{\kern0pt}\ \isaconst{length}\ \isavar{cs}{\isasymrbrakk}\ {\isasymLongrightarrow}\ \isavar{ent}\ \isavar{{\isasymGamma}}\ {\isacharparenleft}{\kern0pt}\isaconst{rga{\isachardot}{\kern0pt}dfJn}\ {\isacharparenleft}{\kern0pt}\isaconst{rga{\isachardot}{\kern0pt}cmApp}\ {\isacharparenleft}{\kern0pt}\isaconst{rga{\isachardot}{\kern0pt}gmkRc}\ \isavar{x}\ {\isacharparenleft}{\kern0pt}\isaconst{rga{\isachardot}{\kern0pt}gmk{\isacharunderscore}{\kern0pt}tupC}\ \isavar{cs}{\isacharparenright}{\kern0pt}\ {\isacharparenleft}{\kern0pt}\isaconst{rga{\isachardot}{\kern0pt}cmApp}\ \isaconst{rga{\isachardot}{\kern0pt}cmK}\ \isaconst{rga{\isachardot}{\kern0pt}gmkSh}{\isacharparenright}{\kern0pt}{\isacharparenright}{\kern0pt}\ \isaconst{rga{\isachardot}{\kern0pt}cmK}{\isacharparenright}{\kern0pt}\ {\isacharparenleft}{\kern0pt}\isavar{cs}\ {\isacharbang}{\kern0pt}\ \isavar{m}{\isacharparenright}{\kern0pt}{\isacharparenright}{\kern0pt}}%
}%
\SNIP{Hybrids-Paper-Statements:thm:rim-gmk-jn-split+1-0}{%
\isakeywordONE{thm}\isamarkupfalse%
\ rim{\isacharunderscore}{\kern0pt}gmk{\isacharunderscore}{\kern0pt}jn{\isacharunderscore}{\kern0pt}split%
\isanewline%
}%
\SNIP{Hybrids-Paper-Statements:thm:rim-gmk-jn-split+1-1}{%
\isa{{\isasymlbrakk}\isaconst{rim{\isacharunderscore}{\kern0pt}kit}\ \isavar{W}\ \isavar{HS}\ \isavar{ent}{\isacharsemicolon}{\kern0pt}\ {\isasymforall}\isabound{e}{\isasymin}\isaconst{set}\ \isavar{{\isasymrho}}{\isachardot}{\kern0pt}\ \isavar{ent}\ \isavar{{\isasymGamma}}\ {\isacharparenleft}{\kern0pt}\isabound{e}\ \isactrlbold N{\isacharparenright}{\kern0pt}{\isasymrbrakk}\ {\isasymLongrightarrow}\ \isavar{ent}\ \isavar{{\isasymGamma}}\ {\isacharparenleft}{\kern0pt}\isaconst{rga{\isachardot}{\kern0pt}dfJn}\ {\isacharparenleft}{\kern0pt}\isaconst{rga{\isachardot}{\kern0pt}gmkC}\ {\isacharparenleft}{\kern0pt}\isaconst{gmsE}\ \isavar{w}\ \isavar{z}{\isacharparenright}{\kern0pt}\ \isavar{{\isasymrho}}{\isacharparenright}{\kern0pt}\ {\isacharparenleft}{\kern0pt}\isaconst{rga{\isachardot}{\kern0pt}gmkC}\ \isavar{z}\ {\isacharparenleft}{\kern0pt}\isaconst{rga{\isachardot}{\kern0pt}dfP{\isadigit{1}}}\ {\isacharparenleft}{\kern0pt}\isaconst{rga{\isachardot}{\kern0pt}gmkC}\ \isavar{w}\ \isavar{{\isasymrho}}{\isacharparenright}{\kern0pt}\ {\isacharhash}{\kern0pt}\ \isaconst{rga{\isachardot}{\kern0pt}dfP{\isadigit{0}}}\ {\isacharparenleft}{\kern0pt}\isaconst{rga{\isachardot}{\kern0pt}gmkC}\ \isavar{w}\ \isavar{{\isasymrho}}{\isacharparenright}{\kern0pt}\ {\isacharhash}{\kern0pt}\ \isavar{{\isasymrho}}{\isacharparenright}{\kern0pt}{\isacharparenright}{\kern0pt}{\isacharparenright}{\kern0pt}}%
}%
\SNIP{Hybrids-Paper-Statements:thm:rim-matP-E+1-0}{%
\isakeywordONE{thm}\isamarkupfalse%
\ rim{\isacharunderscore}{\kern0pt}matP{\isacharunderscore}{\kern0pt}E%
\isanewline%
}%
\SNIP{Hybrids-Paper-Statements:thm:rim-matP-E+1-1}{%
\isa{{\isasymlbrakk}\isaconst{rim{\isacharunderscore}{\kern0pt}kit}\ \isavar{W}\ \isavar{HS}\ \isavar{ent}{\isacharsemicolon}{\kern0pt}\ \isaconst{gmk{\isacharunderscore}{\kern0pt}pos}\ \isavar{X}{\isacharsemicolon}{\kern0pt}\ \isavar{ent}\ \isavar{{\isasymGamma}}\ {\isacharparenleft}{\kern0pt}\isaconst{gmk{\isacharunderscore}{\kern0pt}per}\ \isavar{X}\ \isavar{{\isasymtau}}\ \isavar{{\isasymrho}}\ \isavar{x}\ \isavar{x{\isacharprime}{\kern0pt}}{\isacharparenright}{\kern0pt}{\isacharsemicolon}{\kern0pt}\ \isaconst{rim{\isacharunderscore}{\kern0pt}kit{\isachardot}{\kern0pt}rim{\isacharunderscore}{\kern0pt}envN}\ \isavar{ent}\ \isavar{{\isasymGamma}}\ \isavar{{\isasymrho}}{\isacharsemicolon}{\kern0pt}\ \isavar{ent}\ \isavar{{\isasymGamma}}\ {\isacharparenleft}{\kern0pt}\isavar{x}\ \isactrlbold N{\isacharparenright}{\kern0pt}{\isacharsemicolon}{\kern0pt}\ \isavar{ent}\ \isavar{{\isasymGamma}}\ {\isacharparenleft}{\kern0pt}\isavar{x{\isacharprime}{\kern0pt}}\ \isactrlbold N{\isacharparenright}{\kern0pt}{\isasymrbrakk}\ {\isasymLongrightarrow}\ \isavar{ent}\ \isavar{{\isasymGamma}}\ {\isacharparenleft}{\kern0pt}\isaconst{exq}\ {\isacharparenleft}{\kern0pt}\isaconst{gmk{\isacharunderscore}{\kern0pt}mat}\ \isavar{X}\ \isavar{{\isasymtau}}\ {\isacharparenleft}{\kern0pt}\isaconst{map}\ \isaconst{lift{\isacharunderscore}{\kern0pt}{\isadigit{0}}{\isacharunderscore}{\kern0pt}{\isadigit{1}}}\ \isavar{{\isasymrho}}{\isacharparenright}{\kern0pt}\ {\isacharparenleft}{\kern0pt}{\isasymupharpoonleft}\isavar{x}{\isacharparenright}{\kern0pt}\ {\isacharparenleft}{\kern0pt}{\isasymupharpoonleft}\isavar{x{\isacharprime}{\kern0pt}}{\isacharparenright}{\kern0pt}\ \isactrlbold v\isactrlsub {\isadigit{0}}{\isacharparenright}{\kern0pt}{\isacharparenright}{\kern0pt}}%
}%
\SNIP{Hybrids-Paper-Statements:thm:rim-matP-I+1-0}{%
\isakeywordONE{thm}\isamarkupfalse%
\ rim{\isacharunderscore}{\kern0pt}matP{\isacharunderscore}{\kern0pt}I%
\isanewline%
}%
\SNIP{Hybrids-Paper-Statements:thm:rim-matP-I+1-1}{%
\isa{{\isasymlbrakk}\isaconst{rim{\isacharunderscore}{\kern0pt}kit}\ \isavar{W}\ \isavar{HS}\ \isavar{ent}{\isacharsemicolon}{\kern0pt}\ \isaconst{gmk{\isacharunderscore}{\kern0pt}pos}\ \isavar{X}{\isacharsemicolon}{\kern0pt}\ \isavar{ent}\ \isavar{{\isasymGamma}}\ {\isacharparenleft}{\kern0pt}\isaconst{gmk{\isacharunderscore}{\kern0pt}mat}\ \isavar{X}\ \isavar{{\isasymtau}}\ \isavar{{\isasymrho}}\ \isavar{x}\ \isavar{x{\isacharprime}{\kern0pt}}\ \isavar{w}{\isacharparenright}{\kern0pt}{\isacharsemicolon}{\kern0pt}\ \isaconst{rim{\isacharunderscore}{\kern0pt}kit{\isachardot}{\kern0pt}rim{\isacharunderscore}{\kern0pt}envN}\ \isavar{ent}\ \isavar{{\isasymGamma}}\ \isavar{{\isasymrho}}{\isacharsemicolon}{\kern0pt}\ \isavar{ent}\ \isavar{{\isasymGamma}}\ {\isacharparenleft}{\kern0pt}\isavar{x}\ \isactrlbold N{\isacharparenright}{\kern0pt}{\isacharsemicolon}{\kern0pt}\ \isavar{ent}\ \isavar{{\isasymGamma}}\ {\isacharparenleft}{\kern0pt}\isavar{x{\isacharprime}{\kern0pt}}\ \isactrlbold N{\isacharparenright}{\kern0pt}{\isacharsemicolon}{\kern0pt}\ \isavar{ent}\ \isavar{{\isasymGamma}}\ {\isacharparenleft}{\kern0pt}\isavar{w}\ \isactrlbold N{\isacharparenright}{\kern0pt}{\isasymrbrakk}\ {\isasymLongrightarrow}\ \isavar{ent}\ \isavar{{\isasymGamma}}\ {\isacharparenleft}{\kern0pt}\isaconst{gmk{\isacharunderscore}{\kern0pt}per}\ \isavar{X}\ \isavar{{\isasymtau}}\ \isavar{{\isasymrho}}\ \isavar{x}\ \isavar{x{\isacharprime}{\kern0pt}}{\isacharparenright}{\kern0pt}}%
}%
\SNIP{Hybrids-Paper-Statements:thm:rim-pack+1-0}{%
\isakeywordONE{thm}\isamarkupfalse%
\ rim{\isacharunderscore}{\kern0pt}pack%
\isanewline%
}%
\SNIP{Hybrids-Paper-Statements:thm:rim-pack+1-1}{%
\isa{{\isasymlbrakk}\isaconst{rim{\isacharunderscore}{\kern0pt}kit}\ \isavar{W}\ \isavar{HS}\ \isavar{ent}{\isacharsemicolon}{\kern0pt}\ \isavar{ent}\ \isavar{{\isasymGamma}}\ {\isacharparenleft}{\kern0pt}\isaconst{exq}\ \isavar{P}{\isacharparenright}{\kern0pt}{\isacharsemicolon}{\kern0pt}\ \isavar{ent}\ \isavar{{\isasymGamma}}\ {\isacharparenleft}{\kern0pt}\isaconst{exq}\ \isavar{Q}{\isacharparenright}{\kern0pt}{\isacharsemicolon}{\kern0pt}\ \isavar{W}\ \isavar{P}{\isacharsemicolon}{\kern0pt}\ \isavar{W}\ \isavar{Q}{\isacharsemicolon}{\kern0pt}\ {\isasymAnd}\isabound{{\isasymDelta}}{\isachardot}{\kern0pt}\ {\isasymlbrakk}{\isasymAnd}\isabound{{\isasymphi}}{\isachardot}{\kern0pt}\ \isavar{ent}\ \isavar{{\isasymGamma}}\ \isabound{{\isasymphi}}\ {\isasymLongrightarrow}\ \isavar{ent}\ \isabound{{\isasymDelta}}\ {\isacharparenleft}{\kern0pt}\isaconst{lift}\ {\isadigit{0}}\ {\isadigit{2}}\ \isabound{{\isasymphi}}{\isacharparenright}{\kern0pt}{\isacharsemicolon}{\kern0pt}\ \isavar{ent}\ \isabound{{\isasymDelta}}\ {\isacharparenleft}{\kern0pt}{\isasymupharpoonleft}\isavar{P}{\isacharparenright}{\kern0pt}{\isacharsemicolon}{\kern0pt}\ \isavar{ent}\ \isabound{{\isasymDelta}}\ {\isacharparenleft}{\kern0pt}\isaconst{lift}\ {\isadigit{1}}\ {\isadigit{1}}\ \isavar{Q}{\isacharparenright}{\kern0pt}{\isacharsemicolon}{\kern0pt}\ \isavar{ent}\ \isabound{{\isasymDelta}}\ {\isacharparenleft}{\kern0pt}\isactrlbold v\isactrlsub {\isadigit{0}}\ \isactrlbold N{\isacharparenright}{\kern0pt}{\isacharsemicolon}{\kern0pt}\ \isavar{ent}\ \isabound{{\isasymDelta}}\ {\isacharparenleft}{\kern0pt}\isaconst{trmVar}\ {\isadigit{1}}\ \isactrlbold N{\isacharparenright}{\kern0pt}{\isasymrbrakk}\ {\isasymLongrightarrow}\ \isavar{ent}\ \isabound{{\isasymDelta}}\ {\isacharparenleft}{\kern0pt}\isaconst{bsub}\ {\isacharparenleft}{\kern0pt}\isaconst{rga{\isachardot}{\kern0pt}cpPair}\ {\isacharparenleft}{\kern0pt}\isaconst{trmVar}\ {\isadigit{1}}{\isacharparenright}{\kern0pt}\ \isactrlbold v\isactrlsub {\isadigit{0}}{\isacharparenright}{\kern0pt}\ {\isacharparenleft}{\kern0pt}\isaconst{lift}\ {\isadigit{1}}\ {\isadigit{1}}\ {\isacharparenleft}{\kern0pt}\isaconst{lift}\ {\isadigit{1}}\ {\isadigit{1}}\ \isavar{G}{\isacharparenright}{\kern0pt}{\isacharparenright}{\kern0pt}{\isacharparenright}{\kern0pt}{\isasymrbrakk}\ {\isasymLongrightarrow}\ \isavar{ent}\ \isavar{{\isasymGamma}}\ {\isacharparenleft}{\kern0pt}\isaconst{exq}\ \isavar{G}{\isacharparenright}{\kern0pt}}%
}%
\SNIP{Hybrids-Paper-Statements:thm:rim-viaE+1-0}{%
\isakeywordONE{thm}\isamarkupfalse%
\ rim{\isacharunderscore}{\kern0pt}viaE%
\isanewline%
}%
\SNIP{Hybrids-Paper-Statements:thm:rim-viaE+1-1}{%
\isa{{\isasymlbrakk}\isaconst{rim{\isacharunderscore}{\kern0pt}kit}\ \isavar{W}\ \isavar{HS}\ \isavar{ent}{\isacharsemicolon}{\kern0pt}\ {\isasymAnd}\isabound{{\isasymDelta}}{\isachardot}{\kern0pt}\ {\isasymlbrakk}{\isasymforall}\isabound{e}{\isasymin}\isaconst{set}\ {\isacharparenleft}{\kern0pt}\isaconst{map}\ \isaconst{trmVar}\ {\isacharbrackleft}{\kern0pt}{\isadigit{0}}{\isachardot}{\kern0pt}{\isachardot}{\kern0pt}{\isacharless}{\kern0pt}\isaconst{length}\ \isavar{{\isasymrho}}{\isacharbrackright}{\kern0pt}{\isacharparenright}{\kern0pt}{\isachardot}{\kern0pt}\ \isaconst{prf{\isacharunderscore}{\kern0pt}derives{\isachardot}{\kern0pt}entails}\ \isaconst{rga{\isachardot}{\kern0pt}derives}\ \isabound{{\isasymDelta}}\ {\isacharparenleft}{\kern0pt}\isabound{e}\ \isactrlbold N{\isacharparenright}{\kern0pt}{\isacharsemicolon}{\kern0pt}\ \isaconst{list{\isacharunderscore}{\kern0pt}all}\ {\isacharparenleft}{\kern0pt}\isaconst{prf{\isacharunderscore}{\kern0pt}derives{\isachardot}{\kern0pt}entails}\ \isaconst{rga{\isachardot}{\kern0pt}derives}\ \isabound{{\isasymDelta}}{\isacharparenright}{\kern0pt}\ \isavar{as}{\isasymrbrakk}\ {\isasymLongrightarrow}\ \isaconst{prf{\isacharunderscore}{\kern0pt}derives{\isachardot}{\kern0pt}entails}\ \isaconst{rga{\isachardot}{\kern0pt}derives}\ \isabound{{\isasymDelta}}\ \isavar{c}{\isacharsemicolon}{\kern0pt}\ \isaconst{list{\isacharunderscore}{\kern0pt}all}\ \isaconst{wft}\ \isavar{as}{\isacharsemicolon}{\kern0pt}\ \isaconst{list{\isacharunderscore}{\kern0pt}all}\ \isavar{W}\ \isavar{hs}{\isacharsemicolon}{\kern0pt}\ {\isasymforall}\isabound{e}{\isasymin}\isaconst{set}\ \isavar{{\isasymrho}}{\isachardot}{\kern0pt}\ \isavar{ent}\ \isavar{{\isasymGamma}}\ {\isacharparenleft}{\kern0pt}\isabound{e}\ \isactrlbold N{\isacharparenright}{\kern0pt}{\isacharsemicolon}{\kern0pt}\ \isaconst{list{\isacharunderscore}{\kern0pt}all}\ {\isacharparenleft}{\kern0pt}{\isasymlambda}\isabound{a}{\isachardot}{\kern0pt}\ \isavar{ent}\ \isavar{{\isasymGamma}}\ {\isacharparenleft}{\kern0pt}\isaconst{rim{\isacharunderscore}{\kern0pt}sb}\ {\isacharparenleft}{\kern0pt}\isavar{{\isasymrho}}\ {\isacharat}{\kern0pt}\ \isavar{hs}{\isacharparenright}{\kern0pt}\ {\isasymdownharpoonleft}\ \isabound{a}{\isacharparenright}{\kern0pt}{\isacharparenright}{\kern0pt}\ \isavar{as}{\isacharsemicolon}{\kern0pt}\ \isaconst{rim{\isacharunderscore}{\kern0pt}sb}\ {\isacharparenleft}{\kern0pt}\isavar{{\isasymrho}}\ {\isacharat}{\kern0pt}\ \isavar{hs}{\isacharparenright}{\kern0pt}\ {\isasymdownharpoonleft}\ \isavar{c}\ {\isacharequal}{\kern0pt}\ \isavar{c{\isacharprime}{\kern0pt}}{\isasymrbrakk}\ {\isasymLongrightarrow}\ \isavar{ent}\ \isavar{{\isasymGamma}}\ \isavar{c{\isacharprime}{\kern0pt}}}%
}%
\SNIP{Hybrids-Paper-Statements:thm:rim-viaS+1-0}{%
\isakeywordONE{thm}\isamarkupfalse%
\ rim{\isacharunderscore}{\kern0pt}viaS%
\isanewline%
}%
\SNIP{Hybrids-Paper-Statements:thm:rim-viaS+1-1}{%
\isa{{\isasymlbrakk}\isaconst{rim{\isacharunderscore}{\kern0pt}kit}\ \isavar{W}\ \isavar{HS}\ \isavar{ent}{\isacharsemicolon}{\kern0pt}\ {\isasymAnd}\isabound{{\isasymDelta}}{\isachardot}{\kern0pt}\ \isaconst{list{\isacharunderscore}{\kern0pt}all}\ {\isacharparenleft}{\kern0pt}\isaconst{prf{\isacharunderscore}{\kern0pt}derives{\isachardot}{\kern0pt}entails}\ \isaconst{rga{\isachardot}{\kern0pt}derives}\ \isabound{{\isasymDelta}}{\isacharparenright}{\kern0pt}\ \isavar{as}\ {\isasymLongrightarrow}\ \isaconst{prf{\isacharunderscore}{\kern0pt}derives{\isachardot}{\kern0pt}entails}\ \isaconst{rga{\isachardot}{\kern0pt}derives}\ \isabound{{\isasymDelta}}\ \isavar{c}{\isacharsemicolon}{\kern0pt}\ \isaconst{list{\isacharunderscore}{\kern0pt}all}\ \isaconst{wft}\ \isavar{as}{\isacharsemicolon}{\kern0pt}\ \isaconst{list{\isacharunderscore}{\kern0pt}all}\ \isavar{W}\ \isavar{ts}{\isacharsemicolon}{\kern0pt}\ \isaconst{list{\isacharunderscore}{\kern0pt}all}\ {\isacharparenleft}{\kern0pt}{\isasymlambda}\isabound{a}{\isachardot}{\kern0pt}\ \isavar{ent}\ \isavar{{\isasymGamma}}\ {\isacharparenleft}{\kern0pt}\isaconst{rim{\isacharunderscore}{\kern0pt}sb}\ \isavar{ts}\ {\isasymdownharpoonleft}\ \isabound{a}{\isacharparenright}{\kern0pt}{\isacharparenright}{\kern0pt}\ \isavar{as}{\isacharsemicolon}{\kern0pt}\ \isaconst{rim{\isacharunderscore}{\kern0pt}sb}\ \isavar{ts}\ {\isasymdownharpoonleft}\ \isavar{c}\ {\isacharequal}{\kern0pt}\ \isavar{c{\isacharprime}{\kern0pt}}{\isasymrbrakk}\ {\isasymLongrightarrow}\ \isavar{ent}\ \isavar{{\isasymGamma}}\ \isavar{c{\isacharprime}{\kern0pt}}}%
}%
\SNIP{Hybrids-Paper-Statements:thm:rim-hyp-per+3-0}{%
\isakeywordONE{thm}\isamarkupfalse%
\ rim{\isacharunderscore}{\kern0pt}hyp{\isacharunderscore}{\kern0pt}per%
\isanewline%
}%
\SNIP{Hybrids-Paper-Statements:thm:rim-hyp-per+3-1}{%
\isa{{\isasymlbrakk}\isaconst{rim{\isacharunderscore}{\kern0pt}kit}\ \isavar{W}\ \isavar{HS}\ \isavar{ent}{\isacharsemicolon}{\kern0pt}\ \isavar{ent}\ \isavar{{\isasymGamma}}\ {\isacharparenleft}{\kern0pt}\isaconst{rim{\isacharunderscore}{\kern0pt}hyp}\ \isavar{imp}\ \isavar{X}\ \isavar{{\isasymtau}}\ \isavar{{\isasymrho}}\ \isavar{x}\ \isavar{x{\isacharprime}{\kern0pt}}\ \isavar{w}{\isacharparenright}{\kern0pt}{\isacharsemicolon}{\kern0pt}\ \isaconst{rim{\isacharunderscore}{\kern0pt}kit{\isachardot}{\kern0pt}rim{\isacharunderscore}{\kern0pt}envN}\ \isavar{ent}\ \isavar{{\isasymGamma}}\ \isavar{{\isasymrho}}{\isacharsemicolon}{\kern0pt}\ \isavar{ent}\ \isavar{{\isasymGamma}}\ {\isacharparenleft}{\kern0pt}\isavar{x}\ \isactrlbold N{\isacharparenright}{\kern0pt}{\isacharsemicolon}{\kern0pt}\ \isavar{ent}\ \isavar{{\isasymGamma}}\ {\isacharparenleft}{\kern0pt}\isavar{x{\isacharprime}{\kern0pt}}\ \isactrlbold N{\isacharparenright}{\kern0pt}{\isacharsemicolon}{\kern0pt}\ \isavar{ent}\ \isavar{{\isasymGamma}}\ {\isacharparenleft}{\kern0pt}\isavar{w}\ \isactrlbold N{\isacharparenright}{\kern0pt}{\isasymrbrakk}\ {\isasymLongrightarrow}\ \isavar{ent}\ \isavar{{\isasymGamma}}\ {\isacharparenleft}{\kern0pt}\isaconst{rim{\isacharunderscore}{\kern0pt}per}\ \isavar{imp}\ \isavar{X}\ \isavar{{\isasymtau}}\ \isavar{{\isasymrho}}\ \isavar{x}\ \isavar{x{\isacharprime}{\kern0pt}}{\isacharparenright}{\kern0pt}}%
}%
\SNIP{Hybrids-Paper-Statements:context:rim-host-top+3-0}{%
\isakeywordONE{context}\isamarkupfalse%
\ rim{\isacharunderscore}{\kern0pt}host{\isacharunderscore}{\kern0pt}top%
}%
\SNIP{Hybrids-Paper-Statements:thm:rim-soundT+1-0}{%
\isakeywordONE{thm}\isamarkupfalse%
\ rim{\isacharunderscore}{\kern0pt}soundT%
\isanewline%
}%
\SNIP{Hybrids-Paper-Statements:thm:rim-soundT+1-1}{%
\isa{{\isasymlbrakk}\isaconst{rim{\isacharunderscore}{\kern0pt}host{\isacharunderscore}{\kern0pt}top}\ \isavar{W}\ \isavar{HS}\ \isavar{ent}\ \isavar{imp}{\isacharsemicolon}{\kern0pt}\ \isaconst{gml{\isacharunderscore}{\kern0pt}der}\ \isavar{J}{\isacharsemicolon}{\kern0pt}\ \isaconst{gms{\isacharunderscore}{\kern0pt}gml{\isacharunderscore}{\kern0pt}vctx}\ {\isacharparenleft}{\kern0pt}\isaconst{gms{\isacharunderscore}{\kern0pt}gml{\isacharunderscore}{\kern0pt}ctx}\ \isavar{J}{\isacharparenright}{\kern0pt}{\isasymrbrakk}\ {\isasymLongrightarrow}\ \isaconst{rim{\isacharunderscore}{\kern0pt}host{\isachardot}{\kern0pt}rim{\isacharunderscore}{\kern0pt}holds}\ \isavar{ent}\ {\isacharparenleft}{\kern0pt}{\isasymlambda}{\isacharunderscore}{\kern0pt}{\isachardot}{\kern0pt}\ \isaconst{True}{\isacharparenright}{\kern0pt}\ \isavar{imp}\ \isavar{J}}%
}%
\SNIP{Hybrids-Paper-Statements:context:gms-tgt+1-0}{%
\isakeywordONE{context}\isamarkupfalse%
\ gms{\isacharunderscore}{\kern0pt}tgt%
}%
\SNIP{Hybrids-Paper-Statements:thm:s-subTy+1-0}{%
\isakeywordONE{thm}\isamarkupfalse%
\ s{\isacharunderscore}{\kern0pt}subTy%
\isanewline%
}%
\SNIP{Hybrids-Paper-Statements:thm:s-subTy+1-1}{%
\isa{{\isasymlbrakk}\isaconst{gms{\isacharunderscore}{\kern0pt}tgt}\ \isavar{sC}\ \isavar{sT}\ \isavar{sTE}\ \isavar{sE}\ \isavar{sEE}\ \isavar{sExt}\ \isavar{sEmp}\ \isavar{stT}\ \isavar{stO}\ \isavar{sVr}{\isacharsemicolon}{\kern0pt}\ \isavar{sE}\ \isavar{{\isasymDelta}}\ \isavar{x}\ \isavar{X}{\isacharsemicolon}{\kern0pt}\ \isavar{sT}\ {\isacharparenleft}{\kern0pt}\isavar{sExt}\ \isavar{X}\ \isavar{{\isasymDelta}}{\isacharparenright}{\kern0pt}\ \isavar{Y}{\isasymrbrakk}\ {\isasymLongrightarrow}\ \isavar{sT}\ \isavar{{\isasymDelta}}\ {\isacharparenleft}{\kern0pt}\isavar{stT}\ {\isacharparenleft}{\kern0pt}\isaconst{case{\isacharunderscore}{\kern0pt}nat}\ \isavar{x}\ \isavar{sVr}{\isacharparenright}{\kern0pt}\ \isavar{Y}{\isacharparenright}{\kern0pt}}%
}%
\SNIP{Hybrids-Paper-Statements:thm:s-subTyEq+1-0}{%
\isakeywordONE{thm}\isamarkupfalse%
\ s{\isacharunderscore}{\kern0pt}subTyEq%
\isanewline%
}%
\SNIP{Hybrids-Paper-Statements:thm:s-subTyEq+1-1}{%
\isa{{\isasymlbrakk}\isaconst{gms{\isacharunderscore}{\kern0pt}tgt}\ \isavar{sC}\ \isavar{sT}\ \isavar{sTE}\ \isavar{sE}\ \isavar{sEE}\ \isavar{sExt}\ \isavar{sEmp}\ \isavar{stT}\ \isavar{stO}\ \isavar{sVr}{\isacharsemicolon}{\kern0pt}\ \isavar{sEE}\ \isavar{{\isasymDelta}}\ \isavar{x}\ \isavar{x{\isacharprime}{\kern0pt}}\ \isavar{X}{\isacharsemicolon}{\kern0pt}\ \isavar{sTE}\ {\isacharparenleft}{\kern0pt}\isavar{sExt}\ \isavar{X}\ \isavar{{\isasymDelta}}{\isacharparenright}{\kern0pt}\ \isavar{Y}\ \isavar{Y{\isacharprime}{\kern0pt}}{\isasymrbrakk}\ {\isasymLongrightarrow}\ \isavar{sTE}\ \isavar{{\isasymDelta}}\ {\isacharparenleft}{\kern0pt}\isavar{stT}\ {\isacharparenleft}{\kern0pt}\isaconst{case{\isacharunderscore}{\kern0pt}nat}\ \isavar{x}\ \isavar{sVr}{\isacharparenright}{\kern0pt}\ \isavar{Y}{\isacharparenright}{\kern0pt}\ {\isacharparenleft}{\kern0pt}\isavar{stT}\ {\isacharparenleft}{\kern0pt}\isaconst{case{\isacharunderscore}{\kern0pt}nat}\ \isavar{x{\isacharprime}{\kern0pt}}\ \isavar{sVr}{\isacharparenright}{\kern0pt}\ \isavar{Y{\isacharprime}{\kern0pt}}{\isacharparenright}{\kern0pt}}%
}%
\SNIP{Hybrids-Paper-Statements:thm:s-wkEE+1-0}{%
\isakeywordONE{thm}\isamarkupfalse%
\ s{\isacharunderscore}{\kern0pt}wkEE%
\isanewline%
}%
\SNIP{Hybrids-Paper-Statements:thm:s-wkEE+1-1}{%
\isa{{\isasymlbrakk}\isaconst{gms{\isacharunderscore}{\kern0pt}tgt}\ \isavar{sC}\ \isavar{sT}\ \isavar{sTE}\ \isavar{sE}\ \isavar{sEE}\ \isavar{sExt}\ \isavar{sEmp}\ \isavar{stT}\ \isavar{stO}\ \isavar{sVr}{\isacharsemicolon}{\kern0pt}\ \isavar{sEE}\ \isavar{{\isasymDelta}}\ \isavar{x}\ \isavar{y}\ \isavar{X}{\isacharsemicolon}{\kern0pt}\ \isavar{sT}\ \isavar{{\isasymDelta}}\ \isavar{Y}{\isasymrbrakk}\ {\isasymLongrightarrow}\ \isavar{sEE}\ {\isacharparenleft}{\kern0pt}\isavar{sExt}\ \isavar{Y}\ \isavar{{\isasymDelta}}{\isacharparenright}{\kern0pt}\ {\isacharparenleft}{\kern0pt}\isavar{stO}\ {\isacharparenleft}{\kern0pt}{\isasymlambda}\isabound{j}{\isachardot}{\kern0pt}\ \isavar{sVr}\ {\isacharparenleft}{\kern0pt}\isaconst{Suc}\ \isabound{j}{\isacharparenright}{\kern0pt}{\isacharparenright}{\kern0pt}\ \isavar{x}{\isacharparenright}{\kern0pt}\ {\isacharparenleft}{\kern0pt}\isavar{stO}\ {\isacharparenleft}{\kern0pt}{\isasymlambda}\isabound{j}{\isachardot}{\kern0pt}\ \isavar{sVr}\ {\isacharparenleft}{\kern0pt}\isaconst{Suc}\ \isabound{j}{\isacharparenright}{\kern0pt}{\isacharparenright}{\kern0pt}\ \isavar{y}{\isacharparenright}{\kern0pt}\ {\isacharparenleft}{\kern0pt}\isavar{stT}\ {\isacharparenleft}{\kern0pt}{\isasymlambda}\isabound{j}{\isachardot}{\kern0pt}\ \isavar{sVr}\ {\isacharparenleft}{\kern0pt}\isaconst{Suc}\ \isabound{j}{\isacharparenright}{\kern0pt}{\isacharparenright}{\kern0pt}\ \isavar{X}{\isacharparenright}{\kern0pt}}%
}%
\SNIP{Hybrids-Paper-Statements:thm:s-wkT+1-0}{%
\isakeywordONE{thm}\isamarkupfalse%
\ s{\isacharunderscore}{\kern0pt}wkT%
\isanewline%
}%
\SNIP{Hybrids-Paper-Statements:thm:s-wkT+1-1}{%
\isa{{\isasymlbrakk}\isaconst{gms{\isacharunderscore}{\kern0pt}tgt}\ \isavar{sC}\ \isavar{sT}\ \isavar{sTE}\ \isavar{sE}\ \isavar{sEE}\ \isavar{sExt}\ \isavar{sEmp}\ \isavar{stT}\ \isavar{stO}\ \isavar{sVr}{\isacharsemicolon}{\kern0pt}\ \isavar{sT}\ \isavar{{\isasymDelta}}\ \isavar{X}{\isacharsemicolon}{\kern0pt}\ \isavar{sT}\ \isavar{{\isasymDelta}}\ \isavar{Y}{\isasymrbrakk}\ {\isasymLongrightarrow}\ \isavar{sT}\ {\isacharparenleft}{\kern0pt}\isavar{sExt}\ \isavar{Y}\ \isavar{{\isasymDelta}}{\isacharparenright}{\kern0pt}\ {\isacharparenleft}{\kern0pt}\isavar{stT}\ {\isacharparenleft}{\kern0pt}{\isasymlambda}\isabound{j}{\isachardot}{\kern0pt}\ \isavar{sVr}\ {\isacharparenleft}{\kern0pt}\isaconst{Suc}\ \isabound{j}{\isacharparenright}{\kern0pt}{\isacharparenright}{\kern0pt}\ \isavar{X}{\isacharparenright}{\kern0pt}}%
}%
\SNIP{Hybrids-Paper-Statements:context:gms-xid+1-0}{%
\isakeywordONE{context}\isamarkupfalse%
\ gms{\isacharunderscore}{\kern0pt}xid%
}%
\SNIP{Hybrids-Paper-Statements:thm:s-uip+1-0}{%
\isakeywordONE{thm}\isamarkupfalse%
\ s{\isacharunderscore}{\kern0pt}uip%
\isanewline%
}%
\SNIP{Hybrids-Paper-Statements:thm:s-uip+1-1}{%
\isa{{\isasymlbrakk}\isaconst{gms{\isacharunderscore}{\kern0pt}xid}\ \isavar{sC}\ \isavar{sT}\ \isavar{sTE}\ \isavar{sE}\ \isavar{sEE}\ \isavar{sExt}\ \isavar{sEmp}\ \isavar{stT}\ \isavar{stO}\ \isavar{sVr}\ \isavar{jsT}\ \isavar{jsO}\ \isavar{jV}\ \isavar{jlT}\ \isavar{jlO}\ \isavar{jiT}\ \isavar{jiO}\ \isavar{ji{\isadigit{2}}O}\ \isavar{eT}\ \isavar{eO}\ \isavar{jId}\ \isavar{jRefl}\ \isavar{tId}\ \isavar{tRefl}{\isacharsemicolon}{\kern0pt}\ \isavar{sE}\ \isavar{{\isasymDelta}}\ \isavar{w}\ {\isacharparenleft}{\kern0pt}\isavar{tId}\ \isavar{X}\ \isavar{x}\ \isavar{y}{\isacharparenright}{\kern0pt}{\isacharsemicolon}{\kern0pt}\ \isavar{sT}\ \isavar{{\isasymDelta}}\ \isavar{X}{\isacharsemicolon}{\kern0pt}\ \isavar{sE}\ \isavar{{\isasymDelta}}\ \isavar{x}\ \isavar{X}{\isacharsemicolon}{\kern0pt}\ \isavar{sE}\ \isavar{{\isasymDelta}}\ \isavar{y}\ \isavar{X}{\isasymrbrakk}\ {\isasymLongrightarrow}\ \isavar{sEE}\ \isavar{{\isasymDelta}}\ \isavar{w}\ \isavar{tRefl}\ {\isacharparenleft}{\kern0pt}\isavar{tId}\ \isavar{X}\ \isavar{x}\ \isavar{y}{\isacharparenright}{\kern0pt}}%
}%
\SNIP{Hybrids-Paper-Statements:context:gcalc-sig-spine+1-0}{%
\isakeywordONE{context}\isamarkupfalse%
\ gcalc{\isacharunderscore}{\kern0pt}sig{\isacharunderscore}{\kern0pt}spine%
}%
\SNIP{Hybrids-Paper-Statements:thm:sat-gfix2-red+1-0}{%
\isakeywordONE{thm}\isamarkupfalse%
\ sat{\isacharunderscore}{\kern0pt}gfix{\isadigit{2}}{\isacharunderscore}{\kern0pt}red%
\isanewline%
}%
\SNIP{Hybrids-Paper-Statements:thm:sat-gfix2-red+1-1}{%
\isa{{\isasymlbrakk}\isaconst{gcalc{\isacharunderscore}{\kern0pt}sig{\isacharunderscore}{\kern0pt}spine}\ \isavar{W}\ \isavar{HS}\ \isavar{ent}{\isacharsemicolon}{\kern0pt}\ \isavar{W}\ \isavar{B}{\isacharsemicolon}{\kern0pt}\ \isavar{W}\ \isavar{c}{\isacharsemicolon}{\kern0pt}\ \isavar{W}\ \isavar{e}{\isacharsemicolon}{\kern0pt}\ \isavar{ent}\ \isavar{{\isasymGamma}}\ {\isacharparenleft}{\kern0pt}\isaconst{gzms}\ {\isacharbrackleft}{\kern0pt}\isavar{e}{\isacharcomma}{\kern0pt}\ \isavar{c}{\isacharcomma}{\kern0pt}\ \isaconst{rga{\isachardot}{\kern0pt}trmGfix}\ {\isacharparenleft}{\kern0pt}\isactrlbold {\isasymlambda}\isavar{B}{\isacharparenright}{\kern0pt}{\isacharbrackright}{\kern0pt}\ {\isasymdownharpoonleft}\ \isavar{B}{\isacharparenright}{\kern0pt}{\isasymrbrakk}\ {\isasymLongrightarrow}\ \isavar{ent}\ \isavar{{\isasymGamma}}\ {\isacharparenleft}{\kern0pt}\isaconst{rga{\isachardot}{\kern0pt}trmGfix}\ {\isacharparenleft}{\kern0pt}\isactrlbold {\isasymlambda}\isavar{B}{\isacharparenright}{\kern0pt}\ \isactrlbold {\isasymcdot}\ \isavar{c}\ \isactrlbold {\isasymcdot}\ \isavar{e}{\isacharparenright}{\kern0pt}\isasep\isanewline%
}%
\SNIP{Hybrids-Paper-Statements:thm:sat-gfix2-red+1-2}{%
{\isasymlbrakk}\isaconst{gcalc{\isacharunderscore}{\kern0pt}sig{\isacharunderscore}{\kern0pt}spine}\ \isavar{W}\ \isavar{HS}\ \isavar{ent}{\isacharsemicolon}{\kern0pt}\ \isavar{W}\ \isavar{B}{\isacharsemicolon}{\kern0pt}\ \isavar{W}\ \isavar{c}{\isacharsemicolon}{\kern0pt}\ \isavar{W}\ \isavar{e}{\isacharsemicolon}{\kern0pt}\ \isavar{ent}\ \isavar{{\isasymGamma}}\ {\isacharparenleft}{\kern0pt}\isaconst{rga{\isachardot}{\kern0pt}trmGfix}\ {\isacharparenleft}{\kern0pt}\isactrlbold {\isasymlambda}\isavar{B}{\isacharparenright}{\kern0pt}\ \isactrlbold {\isasymcdot}\ \isavar{c}\ \isactrlbold {\isasymcdot}\ \isavar{e}{\isacharparenright}{\kern0pt}{\isasymrbrakk}\ {\isasymLongrightarrow}\ \isavar{ent}\ \isavar{{\isasymGamma}}\ {\isacharparenleft}{\kern0pt}\isaconst{gzms}\ {\isacharbrackleft}{\kern0pt}\isavar{e}{\isacharcomma}{\kern0pt}\ \isavar{c}{\isacharcomma}{\kern0pt}\ \isaconst{rga{\isachardot}{\kern0pt}trmGfix}\ {\isacharparenleft}{\kern0pt}\isactrlbold {\isasymlambda}\isavar{B}{\isacharparenright}{\kern0pt}{\isacharbrackright}{\kern0pt}\ {\isasymdownharpoonleft}\ \isavar{B}{\isacharparenright}{\kern0pt}\isasep\isanewline%
}%
\SNIP{Hybrids-Paper-Statements:thm:sat-gfix2-red+1-3}{%
{\isasymlbrakk}\isaconst{gcalc{\isacharunderscore}{\kern0pt}sig{\isacharunderscore}{\kern0pt}spine}\ \isavar{W}\ \isavar{HS}\ \isavar{ent}{\isacharsemicolon}{\kern0pt}\ \isavar{W}\ \isavar{B}{\isacharsemicolon}{\kern0pt}\ \isavar{W}\ \isavar{c}{\isacharsemicolon}{\kern0pt}\ \isavar{W}\ \isavar{e}{\isacharsemicolon}{\kern0pt}\ \isavar{ent}\ \isavar{{\isasymGamma}}\ {\isacharparenleft}{\kern0pt}\isactrlbold {\isasymnot}\isaconst{rga{\isachardot}{\kern0pt}trmGfix}\ {\isacharparenleft}{\kern0pt}\isactrlbold {\isasymlambda}\isavar{B}{\isacharparenright}{\kern0pt}\ \isactrlbold {\isasymcdot}\ \isavar{c}\ \isactrlbold {\isasymcdot}\ \isavar{e}{\isacharparenright}{\kern0pt}{\isasymrbrakk}\ {\isasymLongrightarrow}\ \isavar{ent}\ \isavar{{\isasymGamma}}\ {\isacharparenleft}{\kern0pt}\isactrlbold {\isasymnot}\isaconst{gzms}\ {\isacharbrackleft}{\kern0pt}\isavar{e}{\isacharcomma}{\kern0pt}\ \isavar{c}{\isacharcomma}{\kern0pt}\ \isaconst{rga{\isachardot}{\kern0pt}trmGfix}\ {\isacharparenleft}{\kern0pt}\isactrlbold {\isasymlambda}\isavar{B}{\isacharparenright}{\kern0pt}{\isacharbrackright}{\kern0pt}\ {\isasymdownharpoonleft}\ \isavar{B}{\isacharparenright}{\kern0pt}\isasep\isanewline%
}%
\SNIP{Hybrids-Paper-Statements:thm:sat-gfix2-red+1-4}{%
{\isasymlbrakk}\isaconst{gcalc{\isacharunderscore}{\kern0pt}sig{\isacharunderscore}{\kern0pt}spine}\ \isavar{W}\ \isavar{HS}\ \isavar{ent}{\isacharsemicolon}{\kern0pt}\ \isavar{W}\ \isavar{B}{\isacharsemicolon}{\kern0pt}\ \isavar{W}\ \isavar{c}{\isacharsemicolon}{\kern0pt}\ \isavar{W}\ \isavar{e}{\isacharsemicolon}{\kern0pt}\ \isavar{ent}\ \isavar{{\isasymGamma}}\ {\isacharparenleft}{\kern0pt}\isactrlbold {\isasymnot}\isaconst{gzms}\ {\isacharbrackleft}{\kern0pt}\isavar{e}{\isacharcomma}{\kern0pt}\ \isavar{c}{\isacharcomma}{\kern0pt}\ \isaconst{rga{\isachardot}{\kern0pt}trmGfix}\ {\isacharparenleft}{\kern0pt}\isactrlbold {\isasymlambda}\isavar{B}{\isacharparenright}{\kern0pt}{\isacharbrackright}{\kern0pt}\ {\isasymdownharpoonleft}\ \isavar{B}{\isacharparenright}{\kern0pt}{\isasymrbrakk}\ {\isasymLongrightarrow}\ \isavar{ent}\ \isavar{{\isasymGamma}}\ {\isacharparenleft}{\kern0pt}\isactrlbold {\isasymnot}\isaconst{rga{\isachardot}{\kern0pt}trmGfix}\ {\isacharparenleft}{\kern0pt}\isactrlbold {\isasymlambda}\isavar{B}{\isacharparenright}{\kern0pt}\ \isactrlbold {\isasymcdot}\ \isavar{c}\ \isactrlbold {\isasymcdot}\ \isavar{e}{\isacharparenright}{\kern0pt}}%
}%
\SNIP{Hybrids-Paper-Statements:context:tc-gzf+1-0}{%
\isakeywordONE{context}\isamarkupfalse%
\ tc{\isacharunderscore}{\kern0pt}gzf%
}%
\SNIP{Hybrids-Paper-Statements:thm:tc-TOT-gzf+1-0}{%
\isakeywordONE{thm}\isamarkupfalse%
\ tc{\isacharunderscore}{\kern0pt}TOT{\isacharunderscore}{\kern0pt}gzf%
\isanewline%
}%
\SNIP{Hybrids-Paper-Statements:thm:tc-TOT-gzf+1-1}{%
\isa{{\isasymlbrakk}\isaconst{tc{\isacharunderscore}{\kern0pt}gzf}\ \isavar{gp}{\isacharsemicolon}{\kern0pt}\ \isaconst{wfcW}\ {\isacharparenleft}{\kern0pt}\isaconst{tgz{\isachardot}{\kern0pt}wftx}\ \isaconst{gzE}{\isacharparenright}{\kern0pt}\ \isavar{{\isasymGamma}}{\isacharsemicolon}{\kern0pt}\ \isaconst{tgz{\isachardot}{\kern0pt}gzf{\isacharunderscore}{\kern0pt}ent}\ \isavar{gp}\ \isavar{{\isasymGamma}}\ {\isacharparenleft}{\kern0pt}\isaconst{tgz{\isachardot}{\kern0pt}gzS}\ \isavar{c}{\isacharparenright}{\kern0pt}{\isacharsemicolon}{\kern0pt}\ \isaconst{tgz{\isachardot}{\kern0pt}gzf{\isacharunderscore}{\kern0pt}ent}\ \isavar{gp}\ \isavar{{\isasymGamma}}\ {\isacharparenleft}{\kern0pt}\isaconst{tgz{\isachardot}{\kern0pt}gzS}\ \isavar{e}{\isacharparenright}{\kern0pt}{\isasymrbrakk}\ {\isasymLongrightarrow}\ \isaconst{tgz{\isachardot}{\kern0pt}gzf{\isacharunderscore}{\kern0pt}ent}\ \isavar{gp}\ \isavar{{\isasymGamma}}\ {\isacharparenleft}{\kern0pt}\isaconst{tgz{\isachardot}{\kern0pt}trmTypeBool}\ {\isacharparenleft}{\kern0pt}\isaconst{tgz{\isachardot}{\kern0pt}tcSat}\ \isavar{c}\ \isavar{e}{\isacharparenright}{\kern0pt}{\isacharparenright}{\kern0pt}}%
}%
\SNIP{Hybrids-Paper-Statements:context:sat-gzf+3-0}{%
\isakeywordONE{context}\isamarkupfalse%
\ sat{\isacharunderscore}{\kern0pt}gzf%
}%
\SNIP{Hybrids-Paper-Statements:thm:zsx-ax-W+1-0}{%
\isakeywordONE{thm}\isamarkupfalse%
\ zsx{\isacharunderscore}{\kern0pt}ax{\isacharunderscore}{\kern0pt}W%
\isanewline%
}%
\SNIP{Hybrids-Paper-Statements:thm:zsx-ax-W+1-1}{%
\isa{\isaconst{sgk{\isachardot}{\kern0pt}wftx}\ \isaconst{gzE}\ \isaconst{sgk{\isachardot}{\kern0pt}satx{\isacharunderscore}{\kern0pt}axIn}\isasep\isanewline%
}%
\SNIP{Hybrids-Paper-Statements:thm:zsx-ax-W+1-2}{%
\isaconst{sgk{\isachardot}{\kern0pt}wftx}\ \isaconst{gzE}\ \isaconst{sgk{\isachardot}{\kern0pt}satx{\isacharunderscore}{\kern0pt}axEq}\isasep\isanewline%
}%
\SNIP{Hybrids-Paper-Statements:thm:zsx-ax-W+1-3}{%
\isaconst{sgk{\isachardot}{\kern0pt}wftx}\ \isaconst{gzE}\ \isaconst{sgk{\isachardot}{\kern0pt}kst{\isachardot}{\kern0pt}satx{\isacharunderscore}{\kern0pt}axNeg}\isasep\isanewline%
}%
\SNIP{Hybrids-Paper-Statements:thm:zsx-ax-W+1-4}{%
\isaconst{sgk{\isachardot}{\kern0pt}wftx}\ \isaconst{gzE}\ \isaconst{sgk{\isachardot}{\kern0pt}kst{\isachardot}{\kern0pt}satx{\isacharunderscore}{\kern0pt}axOr}\isasep\isanewline%
}%
\SNIP{Hybrids-Paper-Statements:thm:zsx-ax-W+1-5}{%
\isaconst{sgk{\isachardot}{\kern0pt}wftx}\ \isaconst{gzE}\ \isaconst{sgk{\isachardot}{\kern0pt}kst{\isachardot}{\kern0pt}satx{\isacharunderscore}{\kern0pt}axAll}\isasep\isanewline%
}%
\SNIP{Hybrids-Paper-Statements:thm:zsx-ax-W+1-6}{%
\isaconst{sgk{\isachardot}{\kern0pt}wftx}\ \isaconst{gzE}\ \isaconst{sgk{\isachardot}{\kern0pt}satx{\isacharunderscore}{\kern0pt}axTarski}}%
}%
\SNIP{Hybrids-Paper-Statements:thm:zsx-ax-closed+1-0}{%
\isakeywordONE{thm}\isamarkupfalse%
\ zsx{\isacharunderscore}{\kern0pt}ax{\isacharunderscore}{\kern0pt}closed%
\isanewline%
}%
\SNIP{Hybrids-Paper-Statements:thm:zsx-ax-closed+1-1}{%
\isa{\isaconst{Syntax{\isacharunderscore}{\kern0pt}Term{\isachardot}{\kern0pt}closed}\ \isaconst{sgk{\isachardot}{\kern0pt}satx{\isacharunderscore}{\kern0pt}axIn}\isasep\isanewline%
}%
\SNIP{Hybrids-Paper-Statements:thm:zsx-ax-closed+1-2}{%
\isaconst{Syntax{\isacharunderscore}{\kern0pt}Term{\isachardot}{\kern0pt}closed}\ \isaconst{sgk{\isachardot}{\kern0pt}satx{\isacharunderscore}{\kern0pt}axEq}\isasep\isanewline%
}%
\SNIP{Hybrids-Paper-Statements:thm:zsx-ax-closed+1-3}{%
\isaconst{Syntax{\isacharunderscore}{\kern0pt}Term{\isachardot}{\kern0pt}closed}\ \isaconst{sgk{\isachardot}{\kern0pt}kst{\isachardot}{\kern0pt}satx{\isacharunderscore}{\kern0pt}axNeg}\isasep\isanewline%
}%
\SNIP{Hybrids-Paper-Statements:thm:zsx-ax-closed+1-4}{%
\isaconst{Syntax{\isacharunderscore}{\kern0pt}Term{\isachardot}{\kern0pt}closed}\ \isaconst{sgk{\isachardot}{\kern0pt}kst{\isachardot}{\kern0pt}satx{\isacharunderscore}{\kern0pt}axOr}\isasep\isanewline%
}%
\SNIP{Hybrids-Paper-Statements:thm:zsx-ax-closed+1-5}{%
\isaconst{Syntax{\isacharunderscore}{\kern0pt}Term{\isachardot}{\kern0pt}closed}\ \isaconst{sgk{\isachardot}{\kern0pt}kst{\isachardot}{\kern0pt}satx{\isacharunderscore}{\kern0pt}axAll}\isasep\isanewline%
}%
\SNIP{Hybrids-Paper-Statements:thm:zsx-ax-closed+1-6}{%
\isaconst{Syntax{\isacharunderscore}{\kern0pt}Term{\isachardot}{\kern0pt}closed}\ \isaconst{sgk{\isachardot}{\kern0pt}satx{\isacharunderscore}{\kern0pt}axTarski}}%
}%
\SNIP{Hybrids-Paper-Statements:context:sri-sound+7-0}{%
\isakeywordONE{context}\isamarkupfalse%
\ sri{\isacharunderscore}{\kern0pt}sound%
}%
\SNIP{Hybrids-Paper-Statements:thm:X-sound+3-0}{%
\isakeywordONE{thm}\isamarkupfalse%
\ X{\isacharunderscore}{\kern0pt}sound%
\isanewline%
}%
\SNIP{Hybrids-Paper-Statements:thm:X-sound+3-1}{%
\isa{{\isasymlbrakk}\isaconst{sri{\isacharunderscore}{\kern0pt}sound}\ \isavar{slt}\ \isavar{sR}\ \isavar{E}\ \isavar{ar}\ \isavar{lv}\ \isavar{ante}\ \isavar{X}{\isacharsemicolon}{\kern0pt}\ \isavar{X}\ \isavar{P}\ \isavar{H}\ \isavar{c}{\isacharsemicolon}{\kern0pt}\ \isaconst{prf{\isacharunderscore}{\kern0pt}derives{\isachardot}{\kern0pt}valid}\ {\isacharparenleft}{\kern0pt}\isaconst{sri{\isacharunderscore}{\kern0pt}host{\isachardot}{\kern0pt}sri{\isacharunderscore}{\kern0pt}derives}\ \isavar{E}\ \isavar{ar}\ \isavar{ante}\ \isavar{X}\ {\isacharparenleft}{\kern0pt}{\isasymlambda}{\isacharunderscore}{\kern0pt}\ {\isacharunderscore}{\kern0pt}{\isachardot}{\kern0pt}\ {\isacharbrackleft}{\kern0pt}{\isacharbrackright}{\kern0pt}{\isacharparenright}{\kern0pt}{\isacharparenright}{\kern0pt}\ \isavar{P}{\isacharsemicolon}{\kern0pt}\ {\isasymAnd}\isabound{H{\isacharprime}{\kern0pt}}\ \isabound{c{\isacharprime}{\kern0pt}}{\isachardot}{\kern0pt}\ {\isasymlbrakk}\isavar{P}\ {\isasymC}{\isasymlbrakk}\isabound{H{\isacharprime}{\kern0pt}}\ {\isasymturnstile}\ \isabound{c{\isacharprime}{\kern0pt}}{\isasymrbrakk}{\isacharsemicolon}{\kern0pt}\ \isaconst{wfcW}\ {\isacharparenleft}{\kern0pt}\isaconst{wftx}\ \isavar{E}{\isacharparenright}{\kern0pt}\ \isabound{H{\isacharprime}{\kern0pt}}{\isasymrbrakk}\ {\isasymLongrightarrow}\ \isaconst{sri{\isacharunderscore}{\kern0pt}host{\isachardot}{\kern0pt}sri{\isacharunderscore}{\kern0pt}owsjt}\ \isavar{slt}\ \isavar{E}\ \isavar{ar}\ \isavar{lv}\ \isavar{ante}\ \isavar{X}\ {\isacharparenleft}{\kern0pt}{\isasymlambda}{\isacharunderscore}{\kern0pt}\ {\isacharunderscore}{\kern0pt}{\isachardot}{\kern0pt}\ {\isacharbrackleft}{\kern0pt}{\isacharbrackright}{\kern0pt}{\isacharparenright}{\kern0pt}\ \isabound{H{\isacharprime}{\kern0pt}}\ \isabound{c{\isacharprime}{\kern0pt}}{\isacharsemicolon}{\kern0pt}\ \isaconst{wfcW}\ {\isacharparenleft}{\kern0pt}\isaconst{wftx}\ \isavar{E}{\isacharparenright}{\kern0pt}\ \isavar{H}{\isasymrbrakk}\ {\isasymLongrightarrow}\ \isaconst{sri{\isacharunderscore}{\kern0pt}host{\isachardot}{\kern0pt}sri{\isacharunderscore}{\kern0pt}owsjt}\ \isavar{slt}\ \isavar{E}\ \isavar{ar}\ \isavar{lv}\ \isavar{ante}\ \isavar{X}\ {\isacharparenleft}{\kern0pt}{\isasymlambda}{\isacharunderscore}{\kern0pt}\ {\isacharunderscore}{\kern0pt}{\isachardot}{\kern0pt}\ {\isacharbrackleft}{\kern0pt}{\isacharbrackright}{\kern0pt}{\isacharparenright}{\kern0pt}\ \isavar{H}\ \isavar{c}}%
}%
\SNIP{Hybrids-Paper-Statements:context:gml-fsig+1-0}{%
\isakeywordONE{context}\isamarkupfalse%
\ gml{\isacharunderscore}{\kern0pt}fsig%
}%
\SNIP{Hybrids-Paper-Statements:thm:gml-ElS+3-0}{%
\isakeywordONE{thm}\isamarkupfalse%
\ gml{\isacharunderscore}{\kern0pt}ElS%
\isanewline%
}%
\SNIP{Hybrids-Paper-Statements:thm:gml-ElS+3-1}{%
\isa{{\isasymlbrakk}\isaconst{gml{\isacharunderscore}{\kern0pt}fsig}\ \isavar{sS}\ \isavar{sEq}\ \isavar{sMem}\ \isavar{sAll}\ \isavar{W}\ \isavar{HS}\ \isavar{ent}\ \isavar{gPi}\ \isavar{gSig}\ \isavar{gPlus}\ \isavar{gId}\ \isavar{gFin}\ \isavar{gNat}\ \isavar{gLam}\ \isavar{gApp}\ \isavar{gPair}\ \isavar{gSpl}\ \isavar{gInl}\ \isavar{gInr}\ \isavar{gCase}\ \isavar{gRefl}\ \isavar{gFinEl}\ \isavar{gFinRec}\ \isavar{gZero}\ \isavar{gSuc}\ \isavar{gRec}{\isacharsemicolon}{\kern0pt}\ \isaconst{gml{\isacharunderscore}{\kern0pt}jsig{\isachardot}{\kern0pt}gml{\isacharunderscore}{\kern0pt}El}\ \isavar{sS}\ \isavar{sMem}\ \isavar{W}\ \isavar{ent}\ {\isacharparenleft}{\kern0pt}{\isasymlambda}\isabound{{\isasymtau}}\ \isabound{u}\ \isabound{A}{\isachardot}{\kern0pt}\ \isabound{{\isasymtau}}\ {\isasymdownharpoonleft}\ \isaconst{gml{\isacharunderscore}{\kern0pt}fsig{\isachardot}{\kern0pt}gml{\isacharunderscore}{\kern0pt}tT}\ \isavar{gPi}\ \isavar{gSig}\ \isavar{gPlus}\ \isavar{gId}\ \isavar{gFin}\ \isavar{gNat}\ \isavar{gLam}\ \isavar{gApp}\ \isavar{gPair}\ \isavar{gSpl}\ \isavar{gInl}\ \isavar{gInr}\ \isavar{gCase}\ \isavar{gRefl}\ \isavar{gFinEl}\ \isavar{gFinRec}\ \isavar{gZero}\ \isavar{gSuc}\ \isavar{gRec}\ \isabound{A}{\isacharparenright}{\kern0pt}\ {\isacharparenleft}{\kern0pt}{\isasymlambda}\isabound{{\isasymtau}}\ \isabound{u}\ \isabound{a}{\isachardot}{\kern0pt}\ \isabound{{\isasymtau}}\ {\isasymdownharpoonleft}\ \isaconst{gml{\isacharunderscore}{\kern0pt}fsig{\isachardot}{\kern0pt}gml{\isacharunderscore}{\kern0pt}tO}\ \isavar{gPi}\ \isavar{gSig}\ \isavar{gPlus}\ \isavar{gId}\ \isavar{gFin}\ \isavar{gNat}\ \isavar{gLam}\ \isavar{gApp}\ \isavar{gPair}\ \isavar{gSpl}\ \isavar{gInl}\ \isavar{gInr}\ \isavar{gCase}\ \isavar{gRefl}\ \isavar{gFinEl}\ \isavar{gFinRec}\ \isavar{gZero}\ \isavar{gSuc}\ \isavar{gRec}\ \isabound{a}{\isacharparenright}{\kern0pt}\ \isavar{gNat}\ \isavar{gBase}\ \isavar{{\isasymGamma}}\ \isavar{a}\ \isavar{A}{\isacharsemicolon}{\kern0pt}\ \isaconst{gml{\isacharunderscore}{\kern0pt}jsig{\isachardot}{\kern0pt}gml{\isacharunderscore}{\kern0pt}ok}\ \isavar{sS}\ \isavar{sMem}\ \isavar{W}\ \isavar{ent}\ {\isacharparenleft}{\kern0pt}{\isasymlambda}\isabound{{\isasymtau}}\ \isabound{u}\ \isabound{A}{\isachardot}{\kern0pt}\ \isabound{{\isasymtau}}\ {\isasymdownharpoonleft}\ \isaconst{gml{\isacharunderscore}{\kern0pt}fsig{\isachardot}{\kern0pt}gml{\isacharunderscore}{\kern0pt}tT}\ \isavar{gPi}\ \isavar{gSig}\ \isavar{gPlus}\ \isavar{gId}\ \isavar{gFin}\ \isavar{gNat}\ \isavar{gLam}\ \isavar{gApp}\ \isavar{gPair}\ \isavar{gSpl}\ \isavar{gInl}\ \isavar{gInr}\ \isavar{gCase}\ \isavar{gRefl}\ \isavar{gFinEl}\ \isavar{gFinRec}\ \isavar{gZero}\ \isavar{gSuc}\ \isavar{gRec}\ \isabound{A}{\isacharparenright}{\kern0pt}\ \isavar{gNat}\ \isavar{gBase}\ \isavar{{\isasymDelta}}\ \isavar{{\isasymtau}}\ \isavar{{\isasymGamma}}{\isasymrbrakk}\ {\isasymLongrightarrow}\ \isavar{ent}\ \isavar{{\isasymDelta}}\ {\isacharparenleft}{\kern0pt}\isavar{sS}\ {\isacharparenleft}{\kern0pt}\isavar{{\isasymtau}}\ {\isasymdownharpoonleft}\ \isaconst{gml{\isacharunderscore}{\kern0pt}fsig{\isachardot}{\kern0pt}gml{\isacharunderscore}{\kern0pt}tO}\ \isavar{gPi}\ \isavar{gSig}\ \isavar{gPlus}\ \isavar{gId}\ \isavar{gFin}\ \isavar{gNat}\ \isavar{gLam}\ \isavar{gApp}\ \isavar{gPair}\ \isavar{gSpl}\ \isavar{gInl}\ \isavar{gInr}\ \isavar{gCase}\ \isavar{gRefl}\ \isavar{gFinEl}\ \isavar{gFinRec}\ \isavar{gZero}\ \isavar{gSuc}\ \isavar{gRec}\ \isavar{a}{\isacharparenright}{\kern0pt}{\isacharparenright}{\kern0pt}}%
}%
\SNIP{Hybrids-Paper-Statements:thm:gml-fam2-M+3-0}{%
\isakeywordONE{thm}\isamarkupfalse%
\ gml{\isacharunderscore}{\kern0pt}fam{\isadigit{2}}{\isacharunderscore}{\kern0pt}M%
\isanewline%
}%
\SNIP{Hybrids-Paper-Statements:thm:gml-fam2-M+3-1}{%
\isa{{\isasymlbrakk}\isaconst{gml{\isacharunderscore}{\kern0pt}fsig}\ \isavar{sS}\ \isavar{sEq}\ \isavar{sMem}\ \isavar{sAll}\ \isavar{W}\ \isavar{HS}\ \isavar{ent}\ \isavar{gPi}\ \isavar{gSig}\ \isavar{gPlus}\ \isavar{gId}\ \isavar{gFin}\ \isavar{gNat}\ \isavar{gLam}\ \isavar{gApp}\ \isavar{gPair}\ \isavar{gSpl}\ \isavar{gInl}\ \isavar{gInr}\ \isavar{gCase}\ \isavar{gRefl}\ \isavar{gFinEl}\ \isavar{gFinRec}\ \isavar{gZero}\ \isavar{gSuc}\ \isavar{gRec}{\isacharsemicolon}{\kern0pt}\ \isaconst{gml{\isacharunderscore}{\kern0pt}jsig{\isachardot}{\kern0pt}gml{\isacharunderscore}{\kern0pt}El}\ \isavar{sS}\ \isavar{sMem}\ \isavar{W}\ \isavar{ent}\ {\isacharparenleft}{\kern0pt}{\isasymlambda}\isabound{{\isasymtau}}\ \isabound{u}\ \isabound{A}{\isachardot}{\kern0pt}\ \isabound{{\isasymtau}}\ {\isasymdownharpoonleft}\ \isaconst{gml{\isacharunderscore}{\kern0pt}fsig{\isachardot}{\kern0pt}gml{\isacharunderscore}{\kern0pt}tT}\ \isavar{gPi}\ \isavar{gSig}\ \isavar{gPlus}\ \isavar{gId}\ \isavar{gFin}\ \isavar{gNat}\ \isavar{gLam}\ \isavar{gApp}\ \isavar{gPair}\ \isavar{gSpl}\ \isavar{gInl}\ \isavar{gInr}\ \isavar{gCase}\ \isavar{gRefl}\ \isavar{gFinEl}\ \isavar{gFinRec}\ \isavar{gZero}\ \isavar{gSuc}\ \isavar{gRec}\ \isabound{A}{\isacharparenright}{\kern0pt}\ {\isacharparenleft}{\kern0pt}{\isasymlambda}\isabound{{\isasymtau}}\ \isabound{u}\ \isabound{a}{\isachardot}{\kern0pt}\ \isabound{{\isasymtau}}\ {\isasymdownharpoonleft}\ \isaconst{gml{\isacharunderscore}{\kern0pt}fsig{\isachardot}{\kern0pt}gml{\isacharunderscore}{\kern0pt}tO}\ \isavar{gPi}\ \isavar{gSig}\ \isavar{gPlus}\ \isavar{gId}\ \isavar{gFin}\ \isavar{gNat}\ \isavar{gLam}\ \isavar{gApp}\ \isavar{gPair}\ \isavar{gSpl}\ \isavar{gInl}\ \isavar{gInr}\ \isavar{gCase}\ \isavar{gRefl}\ \isavar{gFinEl}\ \isavar{gFinRec}\ \isavar{gZero}\ \isavar{gSuc}\ \isavar{gRec}\ \isabound{a}{\isacharparenright}{\kern0pt}\ \isavar{gNat}\ \isavar{gBase}\ {\isacharparenleft}{\kern0pt}\isavar{B}\ {\isacharhash}{\kern0pt}\ \isavar{A}\ {\isacharhash}{\kern0pt}\ \isavar{{\isasymGamma}}{\isacharparenright}{\kern0pt}\ \isavar{d}\ \isavar{D}{\isacharsemicolon}{\kern0pt}\ \isaconst{gml{\isacharunderscore}{\kern0pt}jsig{\isachardot}{\kern0pt}gml{\isacharunderscore}{\kern0pt}ok}\ \isavar{sS}\ \isavar{sMem}\ \isavar{W}\ \isavar{ent}\ {\isacharparenleft}{\kern0pt}{\isasymlambda}\isabound{{\isasymtau}}\ \isabound{u}\ \isabound{A}{\isachardot}{\kern0pt}\ \isabound{{\isasymtau}}\ {\isasymdownharpoonleft}\ \isaconst{gml{\isacharunderscore}{\kern0pt}fsig{\isachardot}{\kern0pt}gml{\isacharunderscore}{\kern0pt}tT}\ \isavar{gPi}\ \isavar{gSig}\ \isavar{gPlus}\ \isavar{gId}\ \isavar{gFin}\ \isavar{gNat}\ \isavar{gLam}\ \isavar{gApp}\ \isavar{gPair}\ \isavar{gSpl}\ \isavar{gInl}\ \isavar{gInr}\ \isavar{gCase}\ \isavar{gRefl}\ \isavar{gFinEl}\ \isavar{gFinRec}\ \isavar{gZero}\ \isavar{gSuc}\ \isavar{gRec}\ \isabound{A}{\isacharparenright}{\kern0pt}\ \isavar{gNat}\ \isavar{gBase}\ \isavar{{\isasymDelta}}\ \isavar{{\isasymtau}}\ \isavar{{\isasymGamma}}{\isacharsemicolon}{\kern0pt}\ \isaconst{wfcW}\ \isavar{W}\ \isavar{{\isasymDelta}{\isacharprime}{\kern0pt}}{\isacharsemicolon}{\kern0pt}\ {\isasymAnd}\isabound{{\isasymphi}}{\isachardot}{\kern0pt}\ \isavar{ent}\ \isavar{{\isasymDelta}}\ \isabound{{\isasymphi}}\ {\isasymLongrightarrow}\ \isavar{ent}\ \isavar{{\isasymDelta}{\isacharprime}{\kern0pt}}\ \isabound{{\isasymphi}}{\isacharsemicolon}{\kern0pt}\ \isavar{ent}\ \isavar{{\isasymDelta}{\isacharprime}{\kern0pt}}\ {\isacharparenleft}{\kern0pt}\isavar{sS}\ \isavar{x}{\isacharparenright}{\kern0pt}{\isacharsemicolon}{\kern0pt}\ \isavar{ent}\ \isavar{{\isasymDelta}{\isacharprime}{\kern0pt}}\ {\isacharparenleft}{\kern0pt}\isavar{sMem}\ \isavar{x}\ {\isacharparenleft}{\kern0pt}\isavar{{\isasymtau}}\ {\isasymdownharpoonleft}\ \isaconst{gml{\isacharunderscore}{\kern0pt}fsig{\isachardot}{\kern0pt}gml{\isacharunderscore}{\kern0pt}tT}\ \isavar{gPi}\ \isavar{gSig}\ \isavar{gPlus}\ \isavar{gId}\ \isavar{gFin}\ \isavar{gNat}\ \isavar{gLam}\ \isavar{gApp}\ \isavar{gPair}\ \isavar{gSpl}\ \isavar{gInl}\ \isavar{gInr}\ \isavar{gCase}\ \isavar{gRefl}\ \isavar{gFinEl}\ \isavar{gFinRec}\ \isavar{gZero}\ \isavar{gSuc}\ \isavar{gRec}\ \isavar{A}{\isacharparenright}{\kern0pt}{\isacharparenright}{\kern0pt}{\isacharsemicolon}{\kern0pt}\ \isavar{ent}\ \isavar{{\isasymDelta}{\isacharprime}{\kern0pt}}\ {\isacharparenleft}{\kern0pt}\isavar{sS}\ \isavar{y}{\isacharparenright}{\kern0pt}{\isacharsemicolon}{\kern0pt}\ \isavar{ent}\ \isavar{{\isasymDelta}{\isacharprime}{\kern0pt}}\ {\isacharparenleft}{\kern0pt}\isavar{sMem}\ \isavar{y}\ {\isacharparenleft}{\kern0pt}\isaconst{bsub}\ \isavar{x}\ {\isacharparenleft}{\kern0pt}\isaconst{subf{\isacharunderscore}{\kern0pt}lift}\ {\isadigit{0}}\ {\isacharparenleft}{\kern0pt}\isaconst{Suc}\ {\isadigit{0}}{\isacharparenright}{\kern0pt}\ \isavar{{\isasymtau}}\ {\isasymdownharpoonleft}\ \isaconst{gml{\isacharunderscore}{\kern0pt}fsig{\isachardot}{\kern0pt}gml{\isacharunderscore}{\kern0pt}tT}\ \isavar{gPi}\ \isavar{gSig}\ \isavar{gPlus}\ \isavar{gId}\ \isavar{gFin}\ \isavar{gNat}\ \isavar{gLam}\ \isavar{gApp}\ \isavar{gPair}\ \isavar{gSpl}\ \isavar{gInl}\ \isavar{gInr}\ \isavar{gCase}\ \isavar{gRefl}\ \isavar{gFinEl}\ \isavar{gFinRec}\ \isavar{gZero}\ \isavar{gSuc}\ \isavar{gRec}\ \isavar{B}{\isacharparenright}{\kern0pt}{\isacharparenright}{\kern0pt}{\isacharparenright}{\kern0pt}{\isasymrbrakk}\ {\isasymLongrightarrow}\ \isavar{ent}\ \isavar{{\isasymDelta}{\isacharprime}{\kern0pt}}\ {\isacharparenleft}{\kern0pt}\isavar{sMem}\ {\isacharparenleft}{\kern0pt}\isaconst{gml{\isacharunderscore}{\kern0pt}s{\isadigit{2}}}\ {\isacharparenleft}{\kern0pt}\isaconst{subf{\isacharunderscore}{\kern0pt}lift}\ {\isadigit{0}}\ {\isacharparenleft}{\kern0pt}\isaconst{Suc}\ {\isacharparenleft}{\kern0pt}\isaconst{Suc}\ {\isadigit{0}}{\isacharparenright}{\kern0pt}{\isacharparenright}{\kern0pt}\ \isavar{{\isasymtau}}\ {\isasymdownharpoonleft}\ \isaconst{gml{\isacharunderscore}{\kern0pt}fsig{\isachardot}{\kern0pt}gml{\isacharunderscore}{\kern0pt}tO}\ \isavar{gPi}\ \isavar{gSig}\ \isavar{gPlus}\ \isavar{gId}\ \isavar{gFin}\ \isavar{gNat}\ \isavar{gLam}\ \isavar{gApp}\ \isavar{gPair}\ \isavar{gSpl}\ \isavar{gInl}\ \isavar{gInr}\ \isavar{gCase}\ \isavar{gRefl}\ \isavar{gFinEl}\ \isavar{gFinRec}\ \isavar{gZero}\ \isavar{gSuc}\ \isavar{gRec}\ \isavar{d}{\isacharparenright}{\kern0pt}\ \isavar{x}\ \isavar{y}{\isacharparenright}{\kern0pt}\ {\isacharparenleft}{\kern0pt}\isaconst{case{\isacharunderscore}{\kern0pt}nat}\ \isavar{y}\ {\isacharparenleft}{\kern0pt}\isaconst{case{\isacharunderscore}{\kern0pt}nat}\ \isavar{x}\ \isavar{{\isasymtau}}{\isacharparenright}{\kern0pt}\ {\isasymdownharpoonleft}\ \isaconst{gml{\isacharunderscore}{\kern0pt}fsig{\isachardot}{\kern0pt}gml{\isacharunderscore}{\kern0pt}tT}\ \isavar{gPi}\ \isavar{gSig}\ \isavar{gPlus}\ \isavar{gId}\ \isavar{gFin}\ \isavar{gNat}\ \isavar{gLam}\ \isavar{gApp}\ \isavar{gPair}\ \isavar{gSpl}\ \isavar{gInl}\ \isavar{gInr}\ \isavar{gCase}\ \isavar{gRefl}\ \isavar{gFinEl}\ \isavar{gFinRec}\ \isavar{gZero}\ \isavar{gSuc}\ \isavar{gRec}\ \isavar{D}{\isacharparenright}{\kern0pt}{\isacharparenright}{\kern0pt}}%
}%
\SNIP{Hybrids-Paper-Statements:thm:gml-famT-Eq+3-0}{%
\isakeywordONE{thm}\isamarkupfalse%
\ gml{\isacharunderscore}{\kern0pt}famT{\isacharunderscore}{\kern0pt}Eq%
\isanewline%
}%
\SNIP{Hybrids-Paper-Statements:thm:gml-famT-Eq+3-1}{%
\isa{{\isasymlbrakk}\isaconst{gml{\isacharunderscore}{\kern0pt}fsig}\ \isavar{sS}\ \isavar{sEq}\ \isavar{sMem}\ \isavar{sAll}\ \isavar{W}\ \isavar{HS}\ \isavar{ent}\ \isavar{gPi}\ \isavar{gSig}\ \isavar{gPlus}\ \isavar{gId}\ \isavar{gFin}\ \isavar{gNat}\ \isavar{gLam}\ \isavar{gApp}\ \isavar{gPair}\ \isavar{gSpl}\ \isavar{gInl}\ \isavar{gInr}\ \isavar{gCase}\ \isavar{gRefl}\ \isavar{gFinEl}\ \isavar{gFinRec}\ \isavar{gZero}\ \isavar{gSuc}\ \isavar{gRec}{\isacharsemicolon}{\kern0pt}\ \isaconst{gml{\isacharunderscore}{\kern0pt}jsig{\isachardot}{\kern0pt}gml{\isacharunderscore}{\kern0pt}TyEq}\ \isavar{sS}\ \isavar{sEq}\ \isavar{sMem}\ \isavar{W}\ \isavar{ent}\ {\isacharparenleft}{\kern0pt}{\isasymlambda}\isabound{{\isasymtau}}\ \isabound{u}\ \isabound{A}{\isachardot}{\kern0pt}\ \isabound{{\isasymtau}}\ {\isasymdownharpoonleft}\ \isaconst{gml{\isacharunderscore}{\kern0pt}fsig{\isachardot}{\kern0pt}gml{\isacharunderscore}{\kern0pt}tT}\ \isavar{gPi}\ \isavar{gSig}\ \isavar{gPlus}\ \isavar{gId}\ \isavar{gFin}\ \isavar{gNat}\ \isavar{gLam}\ \isavar{gApp}\ \isavar{gPair}\ \isavar{gSpl}\ \isavar{gInl}\ \isavar{gInr}\ \isavar{gCase}\ \isavar{gRefl}\ \isavar{gFinEl}\ \isavar{gFinRec}\ \isavar{gZero}\ \isavar{gSuc}\ \isavar{gRec}\ \isabound{A}{\isacharparenright}{\kern0pt}\ \isavar{gNat}\ \isavar{gBase}\ {\isacharparenleft}{\kern0pt}\isavar{A}\ {\isacharhash}{\kern0pt}\ \isavar{{\isasymGamma}}{\isacharparenright}{\kern0pt}\ \isavar{B}\ \isavar{B{\isacharprime}{\kern0pt}}{\isacharsemicolon}{\kern0pt}\ \isaconst{gml{\isacharunderscore}{\kern0pt}jsig{\isachardot}{\kern0pt}gml{\isacharunderscore}{\kern0pt}ok}\ \isavar{sS}\ \isavar{sMem}\ \isavar{W}\ \isavar{ent}\ {\isacharparenleft}{\kern0pt}{\isasymlambda}\isabound{{\isasymtau}}\ \isabound{u}\ \isabound{A}{\isachardot}{\kern0pt}\ \isabound{{\isasymtau}}\ {\isasymdownharpoonleft}\ \isaconst{gml{\isacharunderscore}{\kern0pt}fsig{\isachardot}{\kern0pt}gml{\isacharunderscore}{\kern0pt}tT}\ \isavar{gPi}\ \isavar{gSig}\ \isavar{gPlus}\ \isavar{gId}\ \isavar{gFin}\ \isavar{gNat}\ \isavar{gLam}\ \isavar{gApp}\ \isavar{gPair}\ \isavar{gSpl}\ \isavar{gInl}\ \isavar{gInr}\ \isavar{gCase}\ \isavar{gRefl}\ \isavar{gFinEl}\ \isavar{gFinRec}\ \isavar{gZero}\ \isavar{gSuc}\ \isavar{gRec}\ \isabound{A}{\isacharparenright}{\kern0pt}\ \isavar{gNat}\ \isavar{gBase}\ \isavar{{\isasymDelta}}\ \isavar{{\isasymtau}}\ \isavar{{\isasymGamma}}{\isacharsemicolon}{\kern0pt}\ \isaconst{wfcW}\ \isavar{W}\ \isavar{{\isasymDelta}{\isacharprime}{\kern0pt}}{\isacharsemicolon}{\kern0pt}\ {\isasymAnd}\isabound{{\isasymphi}}{\isachardot}{\kern0pt}\ \isavar{ent}\ \isavar{{\isasymDelta}}\ \isabound{{\isasymphi}}\ {\isasymLongrightarrow}\ \isavar{ent}\ \isavar{{\isasymDelta}{\isacharprime}{\kern0pt}}\ \isabound{{\isasymphi}}{\isacharsemicolon}{\kern0pt}\ \isavar{ent}\ \isavar{{\isasymDelta}{\isacharprime}{\kern0pt}}\ {\isacharparenleft}{\kern0pt}\isavar{sS}\ \isavar{x}{\isacharparenright}{\kern0pt}{\isacharsemicolon}{\kern0pt}\ \isavar{ent}\ \isavar{{\isasymDelta}{\isacharprime}{\kern0pt}}\ {\isacharparenleft}{\kern0pt}\isavar{sMem}\ \isavar{x}\ {\isacharparenleft}{\kern0pt}\isavar{{\isasymtau}}\ {\isasymdownharpoonleft}\ \isaconst{gml{\isacharunderscore}{\kern0pt}fsig{\isachardot}{\kern0pt}gml{\isacharunderscore}{\kern0pt}tT}\ \isavar{gPi}\ \isavar{gSig}\ \isavar{gPlus}\ \isavar{gId}\ \isavar{gFin}\ \isavar{gNat}\ \isavar{gLam}\ \isavar{gApp}\ \isavar{gPair}\ \isavar{gSpl}\ \isavar{gInl}\ \isavar{gInr}\ \isavar{gCase}\ \isavar{gRefl}\ \isavar{gFinEl}\ \isavar{gFinRec}\ \isavar{gZero}\ \isavar{gSuc}\ \isavar{gRec}\ \isavar{A}{\isacharparenright}{\kern0pt}{\isacharparenright}{\kern0pt}{\isasymrbrakk}\ {\isasymLongrightarrow}\ \isavar{ent}\ \isavar{{\isasymDelta}{\isacharprime}{\kern0pt}}\ {\isacharparenleft}{\kern0pt}\isavar{sEq}\ {\isacharparenleft}{\kern0pt}\isaconst{bsub}\ \isavar{x}\ {\isacharparenleft}{\kern0pt}\isaconst{subf{\isacharunderscore}{\kern0pt}lift}\ {\isadigit{0}}\ {\isacharparenleft}{\kern0pt}\isaconst{Suc}\ {\isadigit{0}}{\isacharparenright}{\kern0pt}\ \isavar{{\isasymtau}}\ {\isasymdownharpoonleft}\ \isaconst{gml{\isacharunderscore}{\kern0pt}fsig{\isachardot}{\kern0pt}gml{\isacharunderscore}{\kern0pt}tT}\ \isavar{gPi}\ \isavar{gSig}\ \isavar{gPlus}\ \isavar{gId}\ \isavar{gFin}\ \isavar{gNat}\ \isavar{gLam}\ \isavar{gApp}\ \isavar{gPair}\ \isavar{gSpl}\ \isavar{gInl}\ \isavar{gInr}\ \isavar{gCase}\ \isavar{gRefl}\ \isavar{gFinEl}\ \isavar{gFinRec}\ \isavar{gZero}\ \isavar{gSuc}\ \isavar{gRec}\ \isavar{B}{\isacharparenright}{\kern0pt}{\isacharparenright}{\kern0pt}\ {\isacharparenleft}{\kern0pt}\isaconst{bsub}\ \isavar{x}\ {\isacharparenleft}{\kern0pt}\isaconst{subf{\isacharunderscore}{\kern0pt}lift}\ {\isadigit{0}}\ {\isacharparenleft}{\kern0pt}\isaconst{Suc}\ {\isadigit{0}}{\isacharparenright}{\kern0pt}\ \isavar{{\isasymtau}}\ {\isasymdownharpoonleft}\ \isaconst{gml{\isacharunderscore}{\kern0pt}fsig{\isachardot}{\kern0pt}gml{\isacharunderscore}{\kern0pt}tT}\ \isavar{gPi}\ \isavar{gSig}\ \isavar{gPlus}\ \isavar{gId}\ \isavar{gFin}\ \isavar{gNat}\ \isavar{gLam}\ \isavar{gApp}\ \isavar{gPair}\ \isavar{gSpl}\ \isavar{gInl}\ \isavar{gInr}\ \isavar{gCase}\ \isavar{gRefl}\ \isavar{gFinEl}\ \isavar{gFinRec}\ \isavar{gZero}\ \isavar{gSuc}\ \isavar{gRec}\ \isavar{B{\isacharprime}{\kern0pt}}{\isacharparenright}{\kern0pt}{\isacharparenright}{\kern0pt}{\isacharparenright}{\kern0pt}}%
}%
\SNIP{Hybrids-Paper-Statements:thm:gml-fam-Eq+3-0}{%
\isakeywordONE{thm}\isamarkupfalse%
\ gml{\isacharunderscore}{\kern0pt}fam{\isacharunderscore}{\kern0pt}Eq%
\isanewline%
}%
\SNIP{Hybrids-Paper-Statements:thm:gml-fam-Eq+3-1}{%
\isa{{\isasymlbrakk}\isaconst{gml{\isacharunderscore}{\kern0pt}fsig}\ \isavar{sS}\ \isavar{sEq}\ \isavar{sMem}\ \isavar{sAll}\ \isavar{W}\ \isavar{HS}\ \isavar{ent}\ \isavar{gPi}\ \isavar{gSig}\ \isavar{gPlus}\ \isavar{gId}\ \isavar{gFin}\ \isavar{gNat}\ \isavar{gLam}\ \isavar{gApp}\ \isavar{gPair}\ \isavar{gSpl}\ \isavar{gInl}\ \isavar{gInr}\ \isavar{gCase}\ \isavar{gRefl}\ \isavar{gFinEl}\ \isavar{gFinRec}\ \isavar{gZero}\ \isavar{gSuc}\ \isavar{gRec}{\isacharsemicolon}{\kern0pt}\ \isaconst{gml{\isacharunderscore}{\kern0pt}jsig{\isachardot}{\kern0pt}gml{\isacharunderscore}{\kern0pt}ElEq}\ \isavar{sS}\ \isavar{sEq}\ \isavar{sMem}\ \isavar{W}\ \isavar{ent}\ {\isacharparenleft}{\kern0pt}{\isasymlambda}\isabound{{\isasymtau}}\ \isabound{u}\ \isabound{A}{\isachardot}{\kern0pt}\ \isabound{{\isasymtau}}\ {\isasymdownharpoonleft}\ \isaconst{gml{\isacharunderscore}{\kern0pt}fsig{\isachardot}{\kern0pt}gml{\isacharunderscore}{\kern0pt}tT}\ \isavar{gPi}\ \isavar{gSig}\ \isavar{gPlus}\ \isavar{gId}\ \isavar{gFin}\ \isavar{gNat}\ \isavar{gLam}\ \isavar{gApp}\ \isavar{gPair}\ \isavar{gSpl}\ \isavar{gInl}\ \isavar{gInr}\ \isavar{gCase}\ \isavar{gRefl}\ \isavar{gFinEl}\ \isavar{gFinRec}\ \isavar{gZero}\ \isavar{gSuc}\ \isavar{gRec}\ \isabound{A}{\isacharparenright}{\kern0pt}\ {\isacharparenleft}{\kern0pt}{\isasymlambda}\isabound{{\isasymtau}}\ \isabound{u}\ \isabound{a}{\isachardot}{\kern0pt}\ \isabound{{\isasymtau}}\ {\isasymdownharpoonleft}\ \isaconst{gml{\isacharunderscore}{\kern0pt}fsig{\isachardot}{\kern0pt}gml{\isacharunderscore}{\kern0pt}tO}\ \isavar{gPi}\ \isavar{gSig}\ \isavar{gPlus}\ \isavar{gId}\ \isavar{gFin}\ \isavar{gNat}\ \isavar{gLam}\ \isavar{gApp}\ \isavar{gPair}\ \isavar{gSpl}\ \isavar{gInl}\ \isavar{gInr}\ \isavar{gCase}\ \isavar{gRefl}\ \isavar{gFinEl}\ \isavar{gFinRec}\ \isavar{gZero}\ \isavar{gSuc}\ \isavar{gRec}\ \isabound{a}{\isacharparenright}{\kern0pt}\ \isavar{gNat}\ \isavar{gBase}\ {\isacharparenleft}{\kern0pt}\isavar{A}\ {\isacharhash}{\kern0pt}\ \isavar{{\isasymGamma}}{\isacharparenright}{\kern0pt}\ \isavar{b}\ \isavar{b{\isacharprime}{\kern0pt}}\ \isavar{B}{\isacharsemicolon}{\kern0pt}\ \isaconst{gml{\isacharunderscore}{\kern0pt}jsig{\isachardot}{\kern0pt}gml{\isacharunderscore}{\kern0pt}ok}\ \isavar{sS}\ \isavar{sMem}\ \isavar{W}\ \isavar{ent}\ {\isacharparenleft}{\kern0pt}{\isasymlambda}\isabound{{\isasymtau}}\ \isabound{u}\ \isabound{A}{\isachardot}{\kern0pt}\ \isabound{{\isasymtau}}\ {\isasymdownharpoonleft}\ \isaconst{gml{\isacharunderscore}{\kern0pt}fsig{\isachardot}{\kern0pt}gml{\isacharunderscore}{\kern0pt}tT}\ \isavar{gPi}\ \isavar{gSig}\ \isavar{gPlus}\ \isavar{gId}\ \isavar{gFin}\ \isavar{gNat}\ \isavar{gLam}\ \isavar{gApp}\ \isavar{gPair}\ \isavar{gSpl}\ \isavar{gInl}\ \isavar{gInr}\ \isavar{gCase}\ \isavar{gRefl}\ \isavar{gFinEl}\ \isavar{gFinRec}\ \isavar{gZero}\ \isavar{gSuc}\ \isavar{gRec}\ \isabound{A}{\isacharparenright}{\kern0pt}\ \isavar{gNat}\ \isavar{gBase}\ \isavar{{\isasymDelta}}\ \isavar{{\isasymtau}}\ \isavar{{\isasymGamma}}{\isacharsemicolon}{\kern0pt}\ \isaconst{wfcW}\ \isavar{W}\ \isavar{{\isasymDelta}{\isacharprime}{\kern0pt}}{\isacharsemicolon}{\kern0pt}\ {\isasymAnd}\isabound{{\isasymphi}}{\isachardot}{\kern0pt}\ \isavar{ent}\ \isavar{{\isasymDelta}}\ \isabound{{\isasymphi}}\ {\isasymLongrightarrow}\ \isavar{ent}\ \isavar{{\isasymDelta}{\isacharprime}{\kern0pt}}\ \isabound{{\isasymphi}}{\isacharsemicolon}{\kern0pt}\ \isavar{ent}\ \isavar{{\isasymDelta}{\isacharprime}{\kern0pt}}\ {\isacharparenleft}{\kern0pt}\isavar{sS}\ \isavar{x}{\isacharparenright}{\kern0pt}{\isacharsemicolon}{\kern0pt}\ \isavar{ent}\ \isavar{{\isasymDelta}{\isacharprime}{\kern0pt}}\ {\isacharparenleft}{\kern0pt}\isavar{sMem}\ \isavar{x}\ {\isacharparenleft}{\kern0pt}\isavar{{\isasymtau}}\ {\isasymdownharpoonleft}\ \isaconst{gml{\isacharunderscore}{\kern0pt}fsig{\isachardot}{\kern0pt}gml{\isacharunderscore}{\kern0pt}tT}\ \isavar{gPi}\ \isavar{gSig}\ \isavar{gPlus}\ \isavar{gId}\ \isavar{gFin}\ \isavar{gNat}\ \isavar{gLam}\ \isavar{gApp}\ \isavar{gPair}\ \isavar{gSpl}\ \isavar{gInl}\ \isavar{gInr}\ \isavar{gCase}\ \isavar{gRefl}\ \isavar{gFinEl}\ \isavar{gFinRec}\ \isavar{gZero}\ \isavar{gSuc}\ \isavar{gRec}\ \isavar{A}{\isacharparenright}{\kern0pt}{\isacharparenright}{\kern0pt}{\isasymrbrakk}\ {\isasymLongrightarrow}\ \isavar{ent}\ \isavar{{\isasymDelta}{\isacharprime}{\kern0pt}}\ {\isacharparenleft}{\kern0pt}\isavar{sEq}\ {\isacharparenleft}{\kern0pt}\isaconst{bsub}\ \isavar{x}\ {\isacharparenleft}{\kern0pt}\isaconst{subf{\isacharunderscore}{\kern0pt}lift}\ {\isadigit{0}}\ {\isacharparenleft}{\kern0pt}\isaconst{Suc}\ {\isadigit{0}}{\isacharparenright}{\kern0pt}\ \isavar{{\isasymtau}}\ {\isasymdownharpoonleft}\ \isaconst{gml{\isacharunderscore}{\kern0pt}fsig{\isachardot}{\kern0pt}gml{\isacharunderscore}{\kern0pt}tO}\ \isavar{gPi}\ \isavar{gSig}\ \isavar{gPlus}\ \isavar{gId}\ \isavar{gFin}\ \isavar{gNat}\ \isavar{gLam}\ \isavar{gApp}\ \isavar{gPair}\ \isavar{gSpl}\ \isavar{gInl}\ \isavar{gInr}\ \isavar{gCase}\ \isavar{gRefl}\ \isavar{gFinEl}\ \isavar{gFinRec}\ \isavar{gZero}\ \isavar{gSuc}\ \isavar{gRec}\ \isavar{b}{\isacharparenright}{\kern0pt}{\isacharparenright}{\kern0pt}\ {\isacharparenleft}{\kern0pt}\isaconst{bsub}\ \isavar{x}\ {\isacharparenleft}{\kern0pt}\isaconst{subf{\isacharunderscore}{\kern0pt}lift}\ {\isadigit{0}}\ {\isacharparenleft}{\kern0pt}\isaconst{Suc}\ {\isadigit{0}}{\isacharparenright}{\kern0pt}\ \isavar{{\isasymtau}}\ {\isasymdownharpoonleft}\ \isaconst{gml{\isacharunderscore}{\kern0pt}fsig{\isachardot}{\kern0pt}gml{\isacharunderscore}{\kern0pt}tO}\ \isavar{gPi}\ \isavar{gSig}\ \isavar{gPlus}\ \isavar{gId}\ \isavar{gFin}\ \isavar{gNat}\ \isavar{gLam}\ \isavar{gApp}\ \isavar{gPair}\ \isavar{gSpl}\ \isavar{gInl}\ \isavar{gInr}\ \isavar{gCase}\ \isavar{gRefl}\ \isavar{gFinEl}\ \isavar{gFinRec}\ \isavar{gZero}\ \isavar{gSuc}\ \isavar{gRec}\ \isavar{b{\isacharprime}{\kern0pt}}{\isacharparenright}{\kern0pt}{\isacharparenright}{\kern0pt}{\isacharparenright}{\kern0pt}}%
}%
\SNIP{Hybrids-Paper-Statements:thm:gml-fam-M+3-0}{%
\isakeywordONE{thm}\isamarkupfalse%
\ gml{\isacharunderscore}{\kern0pt}fam{\isacharunderscore}{\kern0pt}M%
\isanewline%
}%
\SNIP{Hybrids-Paper-Statements:thm:gml-fam-M+3-1}{%
\isa{{\isasymlbrakk}\isaconst{gml{\isacharunderscore}{\kern0pt}fsig}\ \isavar{sS}\ \isavar{sEq}\ \isavar{sMem}\ \isavar{sAll}\ \isavar{W}\ \isavar{HS}\ \isavar{ent}\ \isavar{gPi}\ \isavar{gSig}\ \isavar{gPlus}\ \isavar{gId}\ \isavar{gFin}\ \isavar{gNat}\ \isavar{gLam}\ \isavar{gApp}\ \isavar{gPair}\ \isavar{gSpl}\ \isavar{gInl}\ \isavar{gInr}\ \isavar{gCase}\ \isavar{gRefl}\ \isavar{gFinEl}\ \isavar{gFinRec}\ \isavar{gZero}\ \isavar{gSuc}\ \isavar{gRec}{\isacharsemicolon}{\kern0pt}\ \isaconst{gml{\isacharunderscore}{\kern0pt}jsig{\isachardot}{\kern0pt}gml{\isacharunderscore}{\kern0pt}El}\ \isavar{sS}\ \isavar{sMem}\ \isavar{W}\ \isavar{ent}\ {\isacharparenleft}{\kern0pt}{\isasymlambda}\isabound{{\isasymtau}}\ \isabound{u}\ \isabound{A}{\isachardot}{\kern0pt}\ \isabound{{\isasymtau}}\ {\isasymdownharpoonleft}\ \isaconst{gml{\isacharunderscore}{\kern0pt}fsig{\isachardot}{\kern0pt}gml{\isacharunderscore}{\kern0pt}tT}\ \isavar{gPi}\ \isavar{gSig}\ \isavar{gPlus}\ \isavar{gId}\ \isavar{gFin}\ \isavar{gNat}\ \isavar{gLam}\ \isavar{gApp}\ \isavar{gPair}\ \isavar{gSpl}\ \isavar{gInl}\ \isavar{gInr}\ \isavar{gCase}\ \isavar{gRefl}\ \isavar{gFinEl}\ \isavar{gFinRec}\ \isavar{gZero}\ \isavar{gSuc}\ \isavar{gRec}\ \isabound{A}{\isacharparenright}{\kern0pt}\ {\isacharparenleft}{\kern0pt}{\isasymlambda}\isabound{{\isasymtau}}\ \isabound{u}\ \isabound{a}{\isachardot}{\kern0pt}\ \isabound{{\isasymtau}}\ {\isasymdownharpoonleft}\ \isaconst{gml{\isacharunderscore}{\kern0pt}fsig{\isachardot}{\kern0pt}gml{\isacharunderscore}{\kern0pt}tO}\ \isavar{gPi}\ \isavar{gSig}\ \isavar{gPlus}\ \isavar{gId}\ \isavar{gFin}\ \isavar{gNat}\ \isavar{gLam}\ \isavar{gApp}\ \isavar{gPair}\ \isavar{gSpl}\ \isavar{gInl}\ \isavar{gInr}\ \isavar{gCase}\ \isavar{gRefl}\ \isavar{gFinEl}\ \isavar{gFinRec}\ \isavar{gZero}\ \isavar{gSuc}\ \isavar{gRec}\ \isabound{a}{\isacharparenright}{\kern0pt}\ \isavar{gNat}\ \isavar{gBase}\ {\isacharparenleft}{\kern0pt}\isavar{A}\ {\isacharhash}{\kern0pt}\ \isavar{{\isasymGamma}}{\isacharparenright}{\kern0pt}\ \isavar{b}\ \isavar{B}{\isacharsemicolon}{\kern0pt}\ \isaconst{gml{\isacharunderscore}{\kern0pt}jsig{\isachardot}{\kern0pt}gml{\isacharunderscore}{\kern0pt}ok}\ \isavar{sS}\ \isavar{sMem}\ \isavar{W}\ \isavar{ent}\ {\isacharparenleft}{\kern0pt}{\isasymlambda}\isabound{{\isasymtau}}\ \isabound{u}\ \isabound{A}{\isachardot}{\kern0pt}\ \isabound{{\isasymtau}}\ {\isasymdownharpoonleft}\ \isaconst{gml{\isacharunderscore}{\kern0pt}fsig{\isachardot}{\kern0pt}gml{\isacharunderscore}{\kern0pt}tT}\ \isavar{gPi}\ \isavar{gSig}\ \isavar{gPlus}\ \isavar{gId}\ \isavar{gFin}\ \isavar{gNat}\ \isavar{gLam}\ \isavar{gApp}\ \isavar{gPair}\ \isavar{gSpl}\ \isavar{gInl}\ \isavar{gInr}\ \isavar{gCase}\ \isavar{gRefl}\ \isavar{gFinEl}\ \isavar{gFinRec}\ \isavar{gZero}\ \isavar{gSuc}\ \isavar{gRec}\ \isabound{A}{\isacharparenright}{\kern0pt}\ \isavar{gNat}\ \isavar{gBase}\ \isavar{{\isasymDelta}}\ \isavar{{\isasymtau}}\ \isavar{{\isasymGamma}}{\isacharsemicolon}{\kern0pt}\ \isaconst{wfcW}\ \isavar{W}\ \isavar{{\isasymDelta}{\isacharprime}{\kern0pt}}{\isacharsemicolon}{\kern0pt}\ {\isasymAnd}\isabound{{\isasymphi}}{\isachardot}{\kern0pt}\ \isavar{ent}\ \isavar{{\isasymDelta}}\ \isabound{{\isasymphi}}\ {\isasymLongrightarrow}\ \isavar{ent}\ \isavar{{\isasymDelta}{\isacharprime}{\kern0pt}}\ \isabound{{\isasymphi}}{\isacharsemicolon}{\kern0pt}\ \isavar{ent}\ \isavar{{\isasymDelta}{\isacharprime}{\kern0pt}}\ {\isacharparenleft}{\kern0pt}\isavar{sS}\ \isavar{x}{\isacharparenright}{\kern0pt}{\isacharsemicolon}{\kern0pt}\ \isavar{ent}\ \isavar{{\isasymDelta}{\isacharprime}{\kern0pt}}\ {\isacharparenleft}{\kern0pt}\isavar{sMem}\ \isavar{x}\ {\isacharparenleft}{\kern0pt}\isavar{{\isasymtau}}\ {\isasymdownharpoonleft}\ \isaconst{gml{\isacharunderscore}{\kern0pt}fsig{\isachardot}{\kern0pt}gml{\isacharunderscore}{\kern0pt}tT}\ \isavar{gPi}\ \isavar{gSig}\ \isavar{gPlus}\ \isavar{gId}\ \isavar{gFin}\ \isavar{gNat}\ \isavar{gLam}\ \isavar{gApp}\ \isavar{gPair}\ \isavar{gSpl}\ \isavar{gInl}\ \isavar{gInr}\ \isavar{gCase}\ \isavar{gRefl}\ \isavar{gFinEl}\ \isavar{gFinRec}\ \isavar{gZero}\ \isavar{gSuc}\ \isavar{gRec}\ \isavar{A}{\isacharparenright}{\kern0pt}{\isacharparenright}{\kern0pt}{\isasymrbrakk}\ {\isasymLongrightarrow}\ \isavar{ent}\ \isavar{{\isasymDelta}{\isacharprime}{\kern0pt}}\ {\isacharparenleft}{\kern0pt}\isavar{sMem}\ {\isacharparenleft}{\kern0pt}\isaconst{bsub}\ \isavar{x}\ {\isacharparenleft}{\kern0pt}\isaconst{subf{\isacharunderscore}{\kern0pt}lift}\ {\isadigit{0}}\ {\isacharparenleft}{\kern0pt}\isaconst{Suc}\ {\isadigit{0}}{\isacharparenright}{\kern0pt}\ \isavar{{\isasymtau}}\ {\isasymdownharpoonleft}\ \isaconst{gml{\isacharunderscore}{\kern0pt}fsig{\isachardot}{\kern0pt}gml{\isacharunderscore}{\kern0pt}tO}\ \isavar{gPi}\ \isavar{gSig}\ \isavar{gPlus}\ \isavar{gId}\ \isavar{gFin}\ \isavar{gNat}\ \isavar{gLam}\ \isavar{gApp}\ \isavar{gPair}\ \isavar{gSpl}\ \isavar{gInl}\ \isavar{gInr}\ \isavar{gCase}\ \isavar{gRefl}\ \isavar{gFinEl}\ \isavar{gFinRec}\ \isavar{gZero}\ \isavar{gSuc}\ \isavar{gRec}\ \isavar{b}{\isacharparenright}{\kern0pt}{\isacharparenright}{\kern0pt}\ {\isacharparenleft}{\kern0pt}\isaconst{bsub}\ \isavar{x}\ {\isacharparenleft}{\kern0pt}\isaconst{subf{\isacharunderscore}{\kern0pt}lift}\ {\isadigit{0}}\ {\isacharparenleft}{\kern0pt}\isaconst{Suc}\ {\isadigit{0}}{\isacharparenright}{\kern0pt}\ \isavar{{\isasymtau}}\ {\isasymdownharpoonleft}\ \isaconst{gml{\isacharunderscore}{\kern0pt}fsig{\isachardot}{\kern0pt}gml{\isacharunderscore}{\kern0pt}tT}\ \isavar{gPi}\ \isavar{gSig}\ \isavar{gPlus}\ \isavar{gId}\ \isavar{gFin}\ \isavar{gNat}\ \isavar{gLam}\ \isavar{gApp}\ \isavar{gPair}\ \isavar{gSpl}\ \isavar{gInl}\ \isavar{gInr}\ \isavar{gCase}\ \isavar{gRefl}\ \isavar{gFinEl}\ \isavar{gFinRec}\ \isavar{gZero}\ \isavar{gSuc}\ \isavar{gRec}\ \isavar{B}{\isacharparenright}{\kern0pt}{\isacharparenright}{\kern0pt}{\isacharparenright}{\kern0pt}}%
}%
\SNIP{Hybrids-Paper-Statements:thm:gml-fam-S+3-0}{%
\isakeywordONE{thm}\isamarkupfalse%
\ gml{\isacharunderscore}{\kern0pt}fam{\isacharunderscore}{\kern0pt}S%
\isanewline%
}%
\SNIP{Hybrids-Paper-Statements:thm:gml-fam-S+3-1}{%
\isa{{\isasymlbrakk}\isaconst{gml{\isacharunderscore}{\kern0pt}fsig}\ \isavar{sS}\ \isavar{sEq}\ \isavar{sMem}\ \isavar{sAll}\ \isavar{W}\ \isavar{HS}\ \isavar{ent}\ \isavar{gPi}\ \isavar{gSig}\ \isavar{gPlus}\ \isavar{gId}\ \isavar{gFin}\ \isavar{gNat}\ \isavar{gLam}\ \isavar{gApp}\ \isavar{gPair}\ \isavar{gSpl}\ \isavar{gInl}\ \isavar{gInr}\ \isavar{gCase}\ \isavar{gRefl}\ \isavar{gFinEl}\ \isavar{gFinRec}\ \isavar{gZero}\ \isavar{gSuc}\ \isavar{gRec}{\isacharsemicolon}{\kern0pt}\ \isaconst{gml{\isacharunderscore}{\kern0pt}jsig{\isachardot}{\kern0pt}gml{\isacharunderscore}{\kern0pt}Ty}\ \isavar{sS}\ \isavar{sMem}\ \isavar{W}\ \isavar{ent}\ {\isacharparenleft}{\kern0pt}{\isasymlambda}\isabound{{\isasymtau}}\ \isabound{u}\ \isabound{A}{\isachardot}{\kern0pt}\ \isabound{{\isasymtau}}\ {\isasymdownharpoonleft}\ \isaconst{gml{\isacharunderscore}{\kern0pt}fsig{\isachardot}{\kern0pt}gml{\isacharunderscore}{\kern0pt}tT}\ \isavar{gPi}\ \isavar{gSig}\ \isavar{gPlus}\ \isavar{gId}\ \isavar{gFin}\ \isavar{gNat}\ \isavar{gLam}\ \isavar{gApp}\ \isavar{gPair}\ \isavar{gSpl}\ \isavar{gInl}\ \isavar{gInr}\ \isavar{gCase}\ \isavar{gRefl}\ \isavar{gFinEl}\ \isavar{gFinRec}\ \isavar{gZero}\ \isavar{gSuc}\ \isavar{gRec}\ \isabound{A}{\isacharparenright}{\kern0pt}\ \isavar{gNat}\ \isavar{gBase}\ {\isacharparenleft}{\kern0pt}\isavar{A}\ {\isacharhash}{\kern0pt}\ \isavar{{\isasymGamma}}{\isacharparenright}{\kern0pt}\ \isavar{B}{\isacharsemicolon}{\kern0pt}\ \isaconst{gml{\isacharunderscore}{\kern0pt}jsig{\isachardot}{\kern0pt}gml{\isacharunderscore}{\kern0pt}ok}\ \isavar{sS}\ \isavar{sMem}\ \isavar{W}\ \isavar{ent}\ {\isacharparenleft}{\kern0pt}{\isasymlambda}\isabound{{\isasymtau}}\ \isabound{u}\ \isabound{A}{\isachardot}{\kern0pt}\ \isabound{{\isasymtau}}\ {\isasymdownharpoonleft}\ \isaconst{gml{\isacharunderscore}{\kern0pt}fsig{\isachardot}{\kern0pt}gml{\isacharunderscore}{\kern0pt}tT}\ \isavar{gPi}\ \isavar{gSig}\ \isavar{gPlus}\ \isavar{gId}\ \isavar{gFin}\ \isavar{gNat}\ \isavar{gLam}\ \isavar{gApp}\ \isavar{gPair}\ \isavar{gSpl}\ \isavar{gInl}\ \isavar{gInr}\ \isavar{gCase}\ \isavar{gRefl}\ \isavar{gFinEl}\ \isavar{gFinRec}\ \isavar{gZero}\ \isavar{gSuc}\ \isavar{gRec}\ \isabound{A}{\isacharparenright}{\kern0pt}\ \isavar{gNat}\ \isavar{gBase}\ \isavar{{\isasymDelta}}\ \isavar{{\isasymtau}}\ \isavar{{\isasymGamma}}{\isacharsemicolon}{\kern0pt}\ \isaconst{wfcW}\ \isavar{W}\ \isavar{{\isasymDelta}{\isacharprime}{\kern0pt}}{\isacharsemicolon}{\kern0pt}\ {\isasymAnd}\isabound{{\isasymphi}}{\isachardot}{\kern0pt}\ \isavar{ent}\ \isavar{{\isasymDelta}}\ \isabound{{\isasymphi}}\ {\isasymLongrightarrow}\ \isavar{ent}\ \isavar{{\isasymDelta}{\isacharprime}{\kern0pt}}\ \isabound{{\isasymphi}}{\isacharsemicolon}{\kern0pt}\ \isavar{ent}\ \isavar{{\isasymDelta}{\isacharprime}{\kern0pt}}\ {\isacharparenleft}{\kern0pt}\isavar{sS}\ \isavar{x}{\isacharparenright}{\kern0pt}{\isacharsemicolon}{\kern0pt}\ \isavar{ent}\ \isavar{{\isasymDelta}{\isacharprime}{\kern0pt}}\ {\isacharparenleft}{\kern0pt}\isavar{sMem}\ \isavar{x}\ {\isacharparenleft}{\kern0pt}\isavar{{\isasymtau}}\ {\isasymdownharpoonleft}\ \isaconst{gml{\isacharunderscore}{\kern0pt}fsig{\isachardot}{\kern0pt}gml{\isacharunderscore}{\kern0pt}tT}\ \isavar{gPi}\ \isavar{gSig}\ \isavar{gPlus}\ \isavar{gId}\ \isavar{gFin}\ \isavar{gNat}\ \isavar{gLam}\ \isavar{gApp}\ \isavar{gPair}\ \isavar{gSpl}\ \isavar{gInl}\ \isavar{gInr}\ \isavar{gCase}\ \isavar{gRefl}\ \isavar{gFinEl}\ \isavar{gFinRec}\ \isavar{gZero}\ \isavar{gSuc}\ \isavar{gRec}\ \isavar{A}{\isacharparenright}{\kern0pt}{\isacharparenright}{\kern0pt}{\isasymrbrakk}\ {\isasymLongrightarrow}\ \isavar{ent}\ \isavar{{\isasymDelta}{\isacharprime}{\kern0pt}}\ {\isacharparenleft}{\kern0pt}\isavar{sS}\ {\isacharparenleft}{\kern0pt}\isaconst{bsub}\ \isavar{x}\ {\isacharparenleft}{\kern0pt}\isaconst{subf{\isacharunderscore}{\kern0pt}lift}\ {\isadigit{0}}\ {\isacharparenleft}{\kern0pt}\isaconst{Suc}\ {\isadigit{0}}{\isacharparenright}{\kern0pt}\ \isavar{{\isasymtau}}\ {\isasymdownharpoonleft}\ \isaconst{gml{\isacharunderscore}{\kern0pt}fsig{\isachardot}{\kern0pt}gml{\isacharunderscore}{\kern0pt}tT}\ \isavar{gPi}\ \isavar{gSig}\ \isavar{gPlus}\ \isavar{gId}\ \isavar{gFin}\ \isavar{gNat}\ \isavar{gLam}\ \isavar{gApp}\ \isavar{gPair}\ \isavar{gSpl}\ \isavar{gInl}\ \isavar{gInr}\ \isavar{gCase}\ \isavar{gRefl}\ \isavar{gFinEl}\ \isavar{gFinRec}\ \isavar{gZero}\ \isavar{gSuc}\ \isavar{gRec}\ \isavar{B}{\isacharparenright}{\kern0pt}{\isacharparenright}{\kern0pt}{\isacharparenright}{\kern0pt}}%
}%
\SNIP{Hybrids-Paper-Statements:thm:gml-inst-eq+3-0}{%
\isakeywordONE{thm}\isamarkupfalse%
\ gml{\isacharunderscore}{\kern0pt}inst{\isacharunderscore}{\kern0pt}eq%
\isanewline%
}%
\SNIP{Hybrids-Paper-Statements:thm:gml-inst-eq+3-1}{%
\isa{\isaconst{gml{\isacharunderscore}{\kern0pt}fsig}\ \isavar{sS}\ \isavar{sEq}\ \isavar{sMem}\ \isavar{sAll}\ \isavar{W}\ \isavar{HS}\ \isavar{ent}\ \isavar{gPi}\ \isavar{gSig}\ \isavar{gPlus}\ \isavar{gId}\ \isavar{gFin}\ \isavar{gNat}\ \isavar{gLam}\ \isavar{gApp}\ \isavar{gPair}\ \isavar{gSpl}\ \isavar{gInl}\ \isavar{gInr}\ \isavar{gCase}\ \isavar{gRefl}\ \isavar{gFinEl}\ \isavar{gFinRec}\ \isavar{gZero}\ \isavar{gSuc}\ \isavar{gRec}\ {\isasymLongrightarrow}\ \isavar{{\isasymtau}}\ {\isasymdownharpoonleft}\ \isaconst{gml{\isacharunderscore}{\kern0pt}fsig{\isachardot}{\kern0pt}gml{\isacharunderscore}{\kern0pt}tT}\ \isavar{gPi}\ \isavar{gSig}\ \isavar{gPlus}\ \isavar{gId}\ \isavar{gFin}\ \isavar{gNat}\ \isavar{gLam}\ \isavar{gApp}\ \isavar{gPair}\ \isavar{gSpl}\ \isavar{gInl}\ \isavar{gInr}\ \isavar{gCase}\ \isavar{gRefl}\ \isavar{gFinEl}\ \isavar{gFinRec}\ \isavar{gZero}\ \isavar{gSuc}\ \isavar{gRec}\ {\isacharparenleft}{\kern0pt}\isaconst{gml{\isacharunderscore}{\kern0pt}instT}\ \isavar{a}\ \isavar{B}{\isacharparenright}{\kern0pt}\ {\isacharequal}{\kern0pt}\ \isaconst{bsub}\ {\isacharparenleft}{\kern0pt}\isavar{{\isasymtau}}\ {\isasymdownharpoonleft}\ \isaconst{gml{\isacharunderscore}{\kern0pt}fsig{\isachardot}{\kern0pt}gml{\isacharunderscore}{\kern0pt}tO}\ \isavar{gPi}\ \isavar{gSig}\ \isavar{gPlus}\ \isavar{gId}\ \isavar{gFin}\ \isavar{gNat}\ \isavar{gLam}\ \isavar{gApp}\ \isavar{gPair}\ \isavar{gSpl}\ \isavar{gInl}\ \isavar{gInr}\ \isavar{gCase}\ \isavar{gRefl}\ \isavar{gFinEl}\ \isavar{gFinRec}\ \isavar{gZero}\ \isavar{gSuc}\ \isavar{gRec}\ \isavar{a}{\isacharparenright}{\kern0pt}\ {\isacharparenleft}{\kern0pt}\isaconst{subf{\isacharunderscore}{\kern0pt}lift}\ {\isadigit{0}}\ {\isacharparenleft}{\kern0pt}\isaconst{Suc}\ {\isadigit{0}}{\isacharparenright}{\kern0pt}\ \isavar{{\isasymtau}}\ {\isasymdownharpoonleft}\ \isaconst{gml{\isacharunderscore}{\kern0pt}fsig{\isachardot}{\kern0pt}gml{\isacharunderscore}{\kern0pt}tT}\ \isavar{gPi}\ \isavar{gSig}\ \isavar{gPlus}\ \isavar{gId}\ \isavar{gFin}\ \isavar{gNat}\ \isavar{gLam}\ \isavar{gApp}\ \isavar{gPair}\ \isavar{gSpl}\ \isavar{gInl}\ \isavar{gInr}\ \isavar{gCase}\ \isavar{gRefl}\ \isavar{gFinEl}\ \isavar{gFinRec}\ \isavar{gZero}\ \isavar{gSuc}\ \isavar{gRec}\ \isavar{B}{\isacharparenright}{\kern0pt}\isasep\isanewline%
}%
\SNIP{Hybrids-Paper-Statements:thm:gml-inst-eq+3-2}{%
\isaconst{gml{\isacharunderscore}{\kern0pt}fsig}\ \isavar{sS}\ \isavar{sEq}\ \isavar{sMem}\ \isavar{sAll}\ \isavar{W}\ \isavar{HS}\ \isavar{ent}\ \isavar{gPi}\ \isavar{gSig}\ \isavar{gPlus}\ \isavar{gId}\ \isavar{gFin}\ \isavar{gNat}\ \isavar{gLam}\ \isavar{gApp}\ \isavar{gPair}\ \isavar{gSpl}\ \isavar{gInl}\ \isavar{gInr}\ \isavar{gCase}\ \isavar{gRefl}\ \isavar{gFinEl}\ \isavar{gFinRec}\ \isavar{gZero}\ \isavar{gSuc}\ \isavar{gRec}\ {\isasymLongrightarrow}\ \isavar{{\isasymtau}}\ {\isasymdownharpoonleft}\ \isaconst{gml{\isacharunderscore}{\kern0pt}fsig{\isachardot}{\kern0pt}gml{\isacharunderscore}{\kern0pt}tO}\ \isavar{gPi}\ \isavar{gSig}\ \isavar{gPlus}\ \isavar{gId}\ \isavar{gFin}\ \isavar{gNat}\ \isavar{gLam}\ \isavar{gApp}\ \isavar{gPair}\ \isavar{gSpl}\ \isavar{gInl}\ \isavar{gInr}\ \isavar{gCase}\ \isavar{gRefl}\ \isavar{gFinEl}\ \isavar{gFinRec}\ \isavar{gZero}\ \isavar{gSuc}\ \isavar{gRec}\ {\isacharparenleft}{\kern0pt}\isaconst{gml{\isacharunderscore}{\kern0pt}instO}\ \isavar{a}\ \isavar{b}{\isacharparenright}{\kern0pt}\ {\isacharequal}{\kern0pt}\ \isaconst{bsub}\ {\isacharparenleft}{\kern0pt}\isavar{{\isasymtau}}\ {\isasymdownharpoonleft}\ \isaconst{gml{\isacharunderscore}{\kern0pt}fsig{\isachardot}{\kern0pt}gml{\isacharunderscore}{\kern0pt}tO}\ \isavar{gPi}\ \isavar{gSig}\ \isavar{gPlus}\ \isavar{gId}\ \isavar{gFin}\ \isavar{gNat}\ \isavar{gLam}\ \isavar{gApp}\ \isavar{gPair}\ \isavar{gSpl}\ \isavar{gInl}\ \isavar{gInr}\ \isavar{gCase}\ \isavar{gRefl}\ \isavar{gFinEl}\ \isavar{gFinRec}\ \isavar{gZero}\ \isavar{gSuc}\ \isavar{gRec}\ \isavar{a}{\isacharparenright}{\kern0pt}\ {\isacharparenleft}{\kern0pt}\isaconst{subf{\isacharunderscore}{\kern0pt}lift}\ {\isadigit{0}}\ {\isacharparenleft}{\kern0pt}\isaconst{Suc}\ {\isadigit{0}}{\isacharparenright}{\kern0pt}\ \isavar{{\isasymtau}}\ {\isasymdownharpoonleft}\ \isaconst{gml{\isacharunderscore}{\kern0pt}fsig{\isachardot}{\kern0pt}gml{\isacharunderscore}{\kern0pt}tO}\ \isavar{gPi}\ \isavar{gSig}\ \isavar{gPlus}\ \isavar{gId}\ \isavar{gFin}\ \isavar{gNat}\ \isavar{gLam}\ \isavar{gApp}\ \isavar{gPair}\ \isavar{gSpl}\ \isavar{gInl}\ \isavar{gInr}\ \isavar{gCase}\ \isavar{gRefl}\ \isavar{gFinEl}\ \isavar{gFinRec}\ \isavar{gZero}\ \isavar{gSuc}\ \isavar{gRec}\ \isavar{b}{\isacharparenright}{\kern0pt}}%
}%
\SNIP{Hybrids-Paper-Statements:thm:gml-inst-eq'+3-0}{%
\isakeywordONE{thm}\isamarkupfalse%
\ gml{\isacharunderscore}{\kern0pt}inst{\isacharunderscore}{\kern0pt}eq{\isacharprime}{\kern0pt}%
\isanewline%
}%
\SNIP{Hybrids-Paper-Statements:thm:gml-inst-eq'+3-1}{%
\isa{\isaconst{gml{\isacharunderscore}{\kern0pt}fsig}\ \isavar{sS}\ \isavar{sEq}\ \isavar{sMem}\ \isavar{sAll}\ \isavar{W}\ \isavar{HS}\ \isavar{ent}\ \isavar{gPi}\ \isavar{gSig}\ \isavar{gPlus}\ \isavar{gId}\ \isavar{gFin}\ \isavar{gNat}\ \isavar{gLam}\ \isavar{gApp}\ \isavar{gPair}\ \isavar{gSpl}\ \isavar{gInl}\ \isavar{gInr}\ \isavar{gCase}\ \isavar{gRefl}\ \isavar{gFinEl}\ \isavar{gFinRec}\ \isavar{gZero}\ \isavar{gSuc}\ \isavar{gRec}\ {\isasymLongrightarrow}\ \isavar{{\isasymtau}}\ {\isasymdownharpoonleft}\ \isaconst{gml{\isacharunderscore}{\kern0pt}fsig{\isachardot}{\kern0pt}gml{\isacharunderscore}{\kern0pt}tT}\ \isavar{gPi}\ \isavar{gSig}\ \isavar{gPlus}\ \isavar{gId}\ \isavar{gFin}\ \isavar{gNat}\ \isavar{gLam}\ \isavar{gApp}\ \isavar{gPair}\ \isavar{gSpl}\ \isavar{gInl}\ \isavar{gInr}\ \isavar{gCase}\ \isavar{gRefl}\ \isavar{gFinEl}\ \isavar{gFinRec}\ \isavar{gZero}\ \isavar{gSuc}\ \isavar{gRec}\ {\isacharparenleft}{\kern0pt}\isaconst{gml{\isacharunderscore}{\kern0pt}instT}\ \isavar{a}\ \isavar{B}{\isacharparenright}{\kern0pt}\ {\isacharequal}{\kern0pt}\ \isaconst{case{\isacharunderscore}{\kern0pt}nat}\ {\isacharparenleft}{\kern0pt}\isavar{{\isasymtau}}\ {\isasymdownharpoonleft}\ \isaconst{gml{\isacharunderscore}{\kern0pt}fsig{\isachardot}{\kern0pt}gml{\isacharunderscore}{\kern0pt}tO}\ \isavar{gPi}\ \isavar{gSig}\ \isavar{gPlus}\ \isavar{gId}\ \isavar{gFin}\ \isavar{gNat}\ \isavar{gLam}\ \isavar{gApp}\ \isavar{gPair}\ \isavar{gSpl}\ \isavar{gInl}\ \isavar{gInr}\ \isavar{gCase}\ \isavar{gRefl}\ \isavar{gFinEl}\ \isavar{gFinRec}\ \isavar{gZero}\ \isavar{gSuc}\ \isavar{gRec}\ \isavar{a}{\isacharparenright}{\kern0pt}\ \isavar{{\isasymtau}}\ {\isasymdownharpoonleft}\ \isaconst{gml{\isacharunderscore}{\kern0pt}fsig{\isachardot}{\kern0pt}gml{\isacharunderscore}{\kern0pt}tT}\ \isavar{gPi}\ \isavar{gSig}\ \isavar{gPlus}\ \isavar{gId}\ \isavar{gFin}\ \isavar{gNat}\ \isavar{gLam}\ \isavar{gApp}\ \isavar{gPair}\ \isavar{gSpl}\ \isavar{gInl}\ \isavar{gInr}\ \isavar{gCase}\ \isavar{gRefl}\ \isavar{gFinEl}\ \isavar{gFinRec}\ \isavar{gZero}\ \isavar{gSuc}\ \isavar{gRec}\ \isavar{B}\isasep\isanewline%
}%
\SNIP{Hybrids-Paper-Statements:thm:gml-inst-eq'+3-2}{%
\isaconst{gml{\isacharunderscore}{\kern0pt}fsig}\ \isavar{sS}\ \isavar{sEq}\ \isavar{sMem}\ \isavar{sAll}\ \isavar{W}\ \isavar{HS}\ \isavar{ent}\ \isavar{gPi}\ \isavar{gSig}\ \isavar{gPlus}\ \isavar{gId}\ \isavar{gFin}\ \isavar{gNat}\ \isavar{gLam}\ \isavar{gApp}\ \isavar{gPair}\ \isavar{gSpl}\ \isavar{gInl}\ \isavar{gInr}\ \isavar{gCase}\ \isavar{gRefl}\ \isavar{gFinEl}\ \isavar{gFinRec}\ \isavar{gZero}\ \isavar{gSuc}\ \isavar{gRec}\ {\isasymLongrightarrow}\ \isavar{{\isasymtau}}\ {\isasymdownharpoonleft}\ \isaconst{gml{\isacharunderscore}{\kern0pt}fsig{\isachardot}{\kern0pt}gml{\isacharunderscore}{\kern0pt}tO}\ \isavar{gPi}\ \isavar{gSig}\ \isavar{gPlus}\ \isavar{gId}\ \isavar{gFin}\ \isavar{gNat}\ \isavar{gLam}\ \isavar{gApp}\ \isavar{gPair}\ \isavar{gSpl}\ \isavar{gInl}\ \isavar{gInr}\ \isavar{gCase}\ \isavar{gRefl}\ \isavar{gFinEl}\ \isavar{gFinRec}\ \isavar{gZero}\ \isavar{gSuc}\ \isavar{gRec}\ {\isacharparenleft}{\kern0pt}\isaconst{gml{\isacharunderscore}{\kern0pt}instO}\ \isavar{a}\ \isavar{b}{\isacharparenright}{\kern0pt}\ {\isacharequal}{\kern0pt}\ \isaconst{case{\isacharunderscore}{\kern0pt}nat}\ {\isacharparenleft}{\kern0pt}\isavar{{\isasymtau}}\ {\isasymdownharpoonleft}\ \isaconst{gml{\isacharunderscore}{\kern0pt}fsig{\isachardot}{\kern0pt}gml{\isacharunderscore}{\kern0pt}tO}\ \isavar{gPi}\ \isavar{gSig}\ \isavar{gPlus}\ \isavar{gId}\ \isavar{gFin}\ \isavar{gNat}\ \isavar{gLam}\ \isavar{gApp}\ \isavar{gPair}\ \isavar{gSpl}\ \isavar{gInl}\ \isavar{gInr}\ \isavar{gCase}\ \isavar{gRefl}\ \isavar{gFinEl}\ \isavar{gFinRec}\ \isavar{gZero}\ \isavar{gSuc}\ \isavar{gRec}\ \isavar{a}{\isacharparenright}{\kern0pt}\ \isavar{{\isasymtau}}\ {\isasymdownharpoonleft}\ \isaconst{gml{\isacharunderscore}{\kern0pt}fsig{\isachardot}{\kern0pt}gml{\isacharunderscore}{\kern0pt}tO}\ \isavar{gPi}\ \isavar{gSig}\ \isavar{gPlus}\ \isavar{gId}\ \isavar{gFin}\ \isavar{gNat}\ \isavar{gLam}\ \isavar{gApp}\ \isavar{gPair}\ \isavar{gSpl}\ \isavar{gInl}\ \isavar{gInr}\ \isavar{gCase}\ \isavar{gRefl}\ \isavar{gFinEl}\ \isavar{gFinRec}\ \isavar{gZero}\ \isavar{gSuc}\ \isavar{gRec}\ \isavar{b}}%
}%
\SNIP{Hybrids-Paper-Statements:thm:gml-ok-Wsl+3-0}{%
\isakeywordONE{thm}\isamarkupfalse%
\ gml{\isacharunderscore}{\kern0pt}ok{\isacharunderscore}{\kern0pt}Wsl%
\isanewline%
}%
\SNIP{Hybrids-Paper-Statements:thm:gml-ok-Wsl+3-1}{%
\isa{{\isasymlbrakk}\isaconst{gml{\isacharunderscore}{\kern0pt}fsig}\ \isavar{sS}\ \isavar{sEq}\ \isavar{sMem}\ \isavar{sAll}\ \isavar{W}\ \isavar{HS}\ \isavar{ent}\ \isavar{gPi}\ \isavar{gSig}\ \isavar{gPlus}\ \isavar{gId}\ \isavar{gFin}\ \isavar{gNat}\ \isavar{gLam}\ \isavar{gApp}\ \isavar{gPair}\ \isavar{gSpl}\ \isavar{gInl}\ \isavar{gInr}\ \isavar{gCase}\ \isavar{gRefl}\ \isavar{gFinEl}\ \isavar{gFinRec}\ \isavar{gZero}\ \isavar{gSuc}\ \isavar{gRec}{\isacharsemicolon}{\kern0pt}\ \isaconst{gml{\isacharunderscore}{\kern0pt}jsig{\isachardot}{\kern0pt}gml{\isacharunderscore}{\kern0pt}ok}\ \isavar{sS}\ \isavar{sMem}\ \isavar{W}\ \isavar{ent}\ {\isacharparenleft}{\kern0pt}{\isasymlambda}\isabound{{\isasymtau}}\ \isabound{u}\ \isabound{A}{\isachardot}{\kern0pt}\ \isabound{{\isasymtau}}\ {\isasymdownharpoonleft}\ \isaconst{gml{\isacharunderscore}{\kern0pt}fsig{\isachardot}{\kern0pt}gml{\isacharunderscore}{\kern0pt}tT}\ \isavar{gPi}\ \isavar{gSig}\ \isavar{gPlus}\ \isavar{gId}\ \isavar{gFin}\ \isavar{gNat}\ \isavar{gLam}\ \isavar{gApp}\ \isavar{gPair}\ \isavar{gSpl}\ \isavar{gInl}\ \isavar{gInr}\ \isavar{gCase}\ \isavar{gRefl}\ \isavar{gFinEl}\ \isavar{gFinRec}\ \isavar{gZero}\ \isavar{gSuc}\ \isavar{gRec}\ \isabound{A}{\isacharparenright}{\kern0pt}\ \isavar{gNat}\ \isavar{gBase}\ \isavar{{\isasymDelta}}\ \isavar{{\isasymtau}}\ \isavar{{\isasymGamma}}{\isasymrbrakk}\ {\isasymLongrightarrow}\ \isavar{W}\ {\isacharparenleft}{\kern0pt}\isaconst{subf{\isacharunderscore}{\kern0pt}lift}\ {\isadigit{0}}\ {\isacharparenleft}{\kern0pt}\isaconst{Suc}\ {\isadigit{0}}{\isacharparenright}{\kern0pt}\ \isavar{{\isasymtau}}\ {\isasymdownharpoonleft}\ \isaconst{gml{\isacharunderscore}{\kern0pt}fsig{\isachardot}{\kern0pt}gml{\isacharunderscore}{\kern0pt}tT}\ \isavar{gPi}\ \isavar{gSig}\ \isavar{gPlus}\ \isavar{gId}\ \isavar{gFin}\ \isavar{gNat}\ \isavar{gLam}\ \isavar{gApp}\ \isavar{gPair}\ \isavar{gSpl}\ \isavar{gInl}\ \isavar{gInr}\ \isavar{gCase}\ \isavar{gRefl}\ \isavar{gFinEl}\ \isavar{gFinRec}\ \isavar{gZero}\ \isavar{gSuc}\ \isavar{gRec}\ \isavar{A}{\isacharparenright}{\kern0pt}\isasep\isanewline%
}%
\SNIP{Hybrids-Paper-Statements:thm:gml-ok-Wsl+3-2}{%
{\isasymlbrakk}\isaconst{gml{\isacharunderscore}{\kern0pt}fsig}\ \isavar{sS}\ \isavar{sEq}\ \isavar{sMem}\ \isavar{sAll}\ \isavar{W}\ \isavar{HS}\ \isavar{ent}\ \isavar{gPi}\ \isavar{gSig}\ \isavar{gPlus}\ \isavar{gId}\ \isavar{gFin}\ \isavar{gNat}\ \isavar{gLam}\ \isavar{gApp}\ \isavar{gPair}\ \isavar{gSpl}\ \isavar{gInl}\ \isavar{gInr}\ \isavar{gCase}\ \isavar{gRefl}\ \isavar{gFinEl}\ \isavar{gFinRec}\ \isavar{gZero}\ \isavar{gSuc}\ \isavar{gRec}{\isacharsemicolon}{\kern0pt}\ \isaconst{gml{\isacharunderscore}{\kern0pt}jsig{\isachardot}{\kern0pt}gml{\isacharunderscore}{\kern0pt}ok}\ \isavar{sS}\ \isavar{sMem}\ \isavar{W}\ \isavar{ent}\ {\isacharparenleft}{\kern0pt}{\isasymlambda}\isabound{{\isasymtau}}\ \isabound{u}\ \isabound{A}{\isachardot}{\kern0pt}\ \isabound{{\isasymtau}}\ {\isasymdownharpoonleft}\ \isaconst{gml{\isacharunderscore}{\kern0pt}fsig{\isachardot}{\kern0pt}gml{\isacharunderscore}{\kern0pt}tT}\ \isavar{gPi}\ \isavar{gSig}\ \isavar{gPlus}\ \isavar{gId}\ \isavar{gFin}\ \isavar{gNat}\ \isavar{gLam}\ \isavar{gApp}\ \isavar{gPair}\ \isavar{gSpl}\ \isavar{gInl}\ \isavar{gInr}\ \isavar{gCase}\ \isavar{gRefl}\ \isavar{gFinEl}\ \isavar{gFinRec}\ \isavar{gZero}\ \isavar{gSuc}\ \isavar{gRec}\ \isabound{A}{\isacharparenright}{\kern0pt}\ \isavar{gNat}\ \isavar{gBase}\ \isavar{{\isasymDelta}}\ \isavar{{\isasymtau}}\ \isavar{{\isasymGamma}}{\isasymrbrakk}\ {\isasymLongrightarrow}\ \isavar{W}\ {\isacharparenleft}{\kern0pt}\isaconst{subf{\isacharunderscore}{\kern0pt}lift}\ {\isadigit{0}}\ {\isacharparenleft}{\kern0pt}\isaconst{Suc}\ {\isadigit{0}}{\isacharparenright}{\kern0pt}\ \isavar{{\isasymtau}}\ {\isasymdownharpoonleft}\ \isaconst{gml{\isacharunderscore}{\kern0pt}fsig{\isachardot}{\kern0pt}gml{\isacharunderscore}{\kern0pt}tO}\ \isavar{gPi}\ \isavar{gSig}\ \isavar{gPlus}\ \isavar{gId}\ \isavar{gFin}\ \isavar{gNat}\ \isavar{gLam}\ \isavar{gApp}\ \isavar{gPair}\ \isavar{gSpl}\ \isavar{gInl}\ \isavar{gInr}\ \isavar{gCase}\ \isavar{gRefl}\ \isavar{gFinEl}\ \isavar{gFinRec}\ \isavar{gZero}\ \isavar{gSuc}\ \isavar{gRec}\ \isavar{a}{\isacharparenright}{\kern0pt}}%
}%
\SNIP{Hybrids-Paper-Statements:thm:gml-ok-ext+3-0}{%
\isakeywordONE{thm}\isamarkupfalse%
\ gml{\isacharunderscore}{\kern0pt}ok{\isacharunderscore}{\kern0pt}ext%
\isanewline%
}%
\SNIP{Hybrids-Paper-Statements:thm:gml-ok-ext+3-1}{%
\isa{{\isasymlbrakk}\isaconst{gml{\isacharunderscore}{\kern0pt}fsig}\ \isavar{sS}\ \isavar{sEq}\ \isavar{sMem}\ \isavar{sAll}\ \isavar{W}\ \isavar{HS}\ \isavar{ent}\ \isavar{gPi}\ \isavar{gSig}\ \isavar{gPlus}\ \isavar{gId}\ \isavar{gFin}\ \isavar{gNat}\ \isavar{gLam}\ \isavar{gApp}\ \isavar{gPair}\ \isavar{gSpl}\ \isavar{gInl}\ \isavar{gInr}\ \isavar{gCase}\ \isavar{gRefl}\ \isavar{gFinEl}\ \isavar{gFinRec}\ \isavar{gZero}\ \isavar{gSuc}\ \isavar{gRec}{\isacharsemicolon}{\kern0pt}\ \isaconst{gml{\isacharunderscore}{\kern0pt}jsig{\isachardot}{\kern0pt}gml{\isacharunderscore}{\kern0pt}ok}\ \isavar{sS}\ \isavar{sMem}\ \isavar{W}\ \isavar{ent}\ {\isacharparenleft}{\kern0pt}{\isasymlambda}\isabound{{\isasymtau}}\ \isabound{u}\ \isabound{A}{\isachardot}{\kern0pt}\ \isabound{{\isasymtau}}\ {\isasymdownharpoonleft}\ \isaconst{gml{\isacharunderscore}{\kern0pt}fsig{\isachardot}{\kern0pt}gml{\isacharunderscore}{\kern0pt}tT}\ \isavar{gPi}\ \isavar{gSig}\ \isavar{gPlus}\ \isavar{gId}\ \isavar{gFin}\ \isavar{gNat}\ \isavar{gLam}\ \isavar{gApp}\ \isavar{gPair}\ \isavar{gSpl}\ \isavar{gInl}\ \isavar{gInr}\ \isavar{gCase}\ \isavar{gRefl}\ \isavar{gFinEl}\ \isavar{gFinRec}\ \isavar{gZero}\ \isavar{gSuc}\ \isavar{gRec}\ \isabound{A}{\isacharparenright}{\kern0pt}\ \isavar{gNat}\ \isavar{gBase}\ \isavar{{\isasymDelta}}\ \isavar{{\isasymtau}}\ \isavar{{\isasymGamma}}{\isacharsemicolon}{\kern0pt}\ \isaconst{wfcW}\ \isavar{W}\ \isavar{{\isasymDelta}{\isacharprime}{\kern0pt}}{\isacharsemicolon}{\kern0pt}\ {\isasymAnd}\isabound{{\isasymphi}}{\isachardot}{\kern0pt}\ \isavar{ent}\ \isavar{{\isasymDelta}}\ \isabound{{\isasymphi}}\ {\isasymLongrightarrow}\ \isavar{ent}\ \isavar{{\isasymDelta}{\isacharprime}{\kern0pt}}\ \isabound{{\isasymphi}}{\isacharsemicolon}{\kern0pt}\ \isavar{ent}\ \isavar{{\isasymDelta}{\isacharprime}{\kern0pt}}\ {\isacharparenleft}{\kern0pt}\isavar{sS}\ \isavar{x}{\isacharparenright}{\kern0pt}{\isacharsemicolon}{\kern0pt}\ \isavar{ent}\ \isavar{{\isasymDelta}{\isacharprime}{\kern0pt}}\ {\isacharparenleft}{\kern0pt}\isavar{sMem}\ \isavar{x}\ {\isacharparenleft}{\kern0pt}\isavar{{\isasymtau}}\ {\isasymdownharpoonleft}\ \isaconst{gml{\isacharunderscore}{\kern0pt}fsig{\isachardot}{\kern0pt}gml{\isacharunderscore}{\kern0pt}tT}\ \isavar{gPi}\ \isavar{gSig}\ \isavar{gPlus}\ \isavar{gId}\ \isavar{gFin}\ \isavar{gNat}\ \isavar{gLam}\ \isavar{gApp}\ \isavar{gPair}\ \isavar{gSpl}\ \isavar{gInl}\ \isavar{gInr}\ \isavar{gCase}\ \isavar{gRefl}\ \isavar{gFinEl}\ \isavar{gFinRec}\ \isavar{gZero}\ \isavar{gSuc}\ \isavar{gRec}\ \isavar{A}{\isacharparenright}{\kern0pt}{\isacharparenright}{\kern0pt}{\isasymrbrakk}\ {\isasymLongrightarrow}\ \isaconst{gml{\isacharunderscore}{\kern0pt}jsig{\isachardot}{\kern0pt}gml{\isacharunderscore}{\kern0pt}ok}\ \isavar{sS}\ \isavar{sMem}\ \isavar{W}\ \isavar{ent}\ {\isacharparenleft}{\kern0pt}{\isasymlambda}\isabound{{\isasymtau}}\ \isabound{u}\ \isabound{A}{\isachardot}{\kern0pt}\ \isabound{{\isasymtau}}\ {\isasymdownharpoonleft}\ \isaconst{gml{\isacharunderscore}{\kern0pt}fsig{\isachardot}{\kern0pt}gml{\isacharunderscore}{\kern0pt}tT}\ \isavar{gPi}\ \isavar{gSig}\ \isavar{gPlus}\ \isavar{gId}\ \isavar{gFin}\ \isavar{gNat}\ \isavar{gLam}\ \isavar{gApp}\ \isavar{gPair}\ \isavar{gSpl}\ \isavar{gInl}\ \isavar{gInr}\ \isavar{gCase}\ \isavar{gRefl}\ \isavar{gFinEl}\ \isavar{gFinRec}\ \isavar{gZero}\ \isavar{gSuc}\ \isavar{gRec}\ \isabound{A}{\isacharparenright}{\kern0pt}\ \isavar{gNat}\ \isavar{gBase}\ \isavar{{\isasymDelta}{\isacharprime}{\kern0pt}}\ {\isacharparenleft}{\kern0pt}\isaconst{case{\isacharunderscore}{\kern0pt}nat}\ \isavar{x}\ \isavar{{\isasymtau}}{\isacharparenright}{\kern0pt}\ {\isacharparenleft}{\kern0pt}\isavar{A}\ {\isacharhash}{\kern0pt}\ \isavar{{\isasymGamma}}{\isacharparenright}{\kern0pt}}%
}%
\SNIP{Hybrids-Paper-Statements:thm:gml-ok-hd+3-0}{%
\isakeywordONE{thm}\isamarkupfalse%
\ gml{\isacharunderscore}{\kern0pt}ok{\isacharunderscore}{\kern0pt}hd%
\isanewline%
}%
\SNIP{Hybrids-Paper-Statements:thm:gml-ok-hd+3-1}{%
\isa{{\isasymlbrakk}\isaconst{gml{\isacharunderscore}{\kern0pt}fsig}\ \isavar{sS}\ \isavar{sEq}\ \isavar{sMem}\ \isavar{sAll}\ \isavar{W}\ \isavar{HS}\ \isavar{ent}\ \isavar{gPi}\ \isavar{gSig}\ \isavar{gPlus}\ \isavar{gId}\ \isavar{gFin}\ \isavar{gNat}\ \isavar{gLam}\ \isavar{gApp}\ \isavar{gPair}\ \isavar{gSpl}\ \isavar{gInl}\ \isavar{gInr}\ \isavar{gCase}\ \isavar{gRefl}\ \isavar{gFinEl}\ \isavar{gFinRec}\ \isavar{gZero}\ \isavar{gSuc}\ \isavar{gRec}{\isacharsemicolon}{\kern0pt}\ \isaconst{gml{\isacharunderscore}{\kern0pt}jsig{\isachardot}{\kern0pt}gml{\isacharunderscore}{\kern0pt}ok}\ \isavar{sS}\ \isavar{sMem}\ \isavar{W}\ \isavar{ent}\ {\isacharparenleft}{\kern0pt}{\isasymlambda}\isabound{{\isasymtau}}\ \isabound{u}\ \isabound{A}{\isachardot}{\kern0pt}\ \isabound{{\isasymtau}}\ {\isasymdownharpoonleft}\ \isaconst{gml{\isacharunderscore}{\kern0pt}fsig{\isachardot}{\kern0pt}gml{\isacharunderscore}{\kern0pt}tT}\ \isavar{gPi}\ \isavar{gSig}\ \isavar{gPlus}\ \isavar{gId}\ \isavar{gFin}\ \isavar{gNat}\ \isavar{gLam}\ \isavar{gApp}\ \isavar{gPair}\ \isavar{gSpl}\ \isavar{gInl}\ \isavar{gInr}\ \isavar{gCase}\ \isavar{gRefl}\ \isavar{gFinEl}\ \isavar{gFinRec}\ \isavar{gZero}\ \isavar{gSuc}\ \isavar{gRec}\ \isabound{A}{\isacharparenright}{\kern0pt}\ \isavar{gNat}\ \isavar{gBase}\ \isavar{{\isasymDelta}}\ \isavar{{\isasymtau}}\ {\isacharparenleft}{\kern0pt}\isavar{A}\ {\isacharhash}{\kern0pt}\ \isavar{{\isasymGamma}}{\isacharparenright}{\kern0pt}{\isasymrbrakk}\ {\isasymLongrightarrow}\ \isavar{ent}\ \isavar{{\isasymDelta}}\ {\isacharparenleft}{\kern0pt}\isavar{sS}\ {\isacharparenleft}{\kern0pt}\isavar{{\isasymtau}}\ {\isadigit{0}}{\isacharparenright}{\kern0pt}{\isacharparenright}{\kern0pt}\isasep\isanewline%
}%
\SNIP{Hybrids-Paper-Statements:thm:gml-ok-hd+3-2}{%
{\isasymlbrakk}\isaconst{gml{\isacharunderscore}{\kern0pt}fsig}\ \isavar{sS}\ \isavar{sEq}\ \isavar{sMem}\ \isavar{sAll}\ \isavar{W}\ \isavar{HS}\ \isavar{ent}\ \isavar{gPi}\ \isavar{gSig}\ \isavar{gPlus}\ \isavar{gId}\ \isavar{gFin}\ \isavar{gNat}\ \isavar{gLam}\ \isavar{gApp}\ \isavar{gPair}\ \isavar{gSpl}\ \isavar{gInl}\ \isavar{gInr}\ \isavar{gCase}\ \isavar{gRefl}\ \isavar{gFinEl}\ \isavar{gFinRec}\ \isavar{gZero}\ \isavar{gSuc}\ \isavar{gRec}{\isacharsemicolon}{\kern0pt}\ \isaconst{gml{\isacharunderscore}{\kern0pt}jsig{\isachardot}{\kern0pt}gml{\isacharunderscore}{\kern0pt}ok}\ \isavar{sS}\ \isavar{sMem}\ \isavar{W}\ \isavar{ent}\ {\isacharparenleft}{\kern0pt}{\isasymlambda}\isabound{{\isasymtau}}\ \isabound{u}\ \isabound{A}{\isachardot}{\kern0pt}\ \isabound{{\isasymtau}}\ {\isasymdownharpoonleft}\ \isaconst{gml{\isacharunderscore}{\kern0pt}fsig{\isachardot}{\kern0pt}gml{\isacharunderscore}{\kern0pt}tT}\ \isavar{gPi}\ \isavar{gSig}\ \isavar{gPlus}\ \isavar{gId}\ \isavar{gFin}\ \isavar{gNat}\ \isavar{gLam}\ \isavar{gApp}\ \isavar{gPair}\ \isavar{gSpl}\ \isavar{gInl}\ \isavar{gInr}\ \isavar{gCase}\ \isavar{gRefl}\ \isavar{gFinEl}\ \isavar{gFinRec}\ \isavar{gZero}\ \isavar{gSuc}\ \isavar{gRec}\ \isabound{A}{\isacharparenright}{\kern0pt}\ \isavar{gNat}\ \isavar{gBase}\ \isavar{{\isasymDelta}}\ \isavar{{\isasymtau}}\ {\isacharparenleft}{\kern0pt}\isavar{A}\ {\isacharhash}{\kern0pt}\ \isavar{{\isasymGamma}}{\isacharparenright}{\kern0pt}{\isasymrbrakk}\ {\isasymLongrightarrow}\ \isavar{ent}\ \isavar{{\isasymDelta}}\ {\isacharparenleft}{\kern0pt}\isavar{sMem}\ {\isacharparenleft}{\kern0pt}\isavar{{\isasymtau}}\ {\isadigit{0}}{\isacharparenright}{\kern0pt}\ {\isacharparenleft}{\kern0pt}{\isacharparenleft}{\kern0pt}{\isasymlambda}\isabound{i}{\isachardot}{\kern0pt}\ \isavar{{\isasymtau}}\ {\isacharparenleft}{\kern0pt}\isaconst{Suc}\ \isabound{i}{\isacharparenright}{\kern0pt}{\isacharparenright}{\kern0pt}\ {\isasymdownharpoonleft}\ \isaconst{gml{\isacharunderscore}{\kern0pt}fsig{\isachardot}{\kern0pt}gml{\isacharunderscore}{\kern0pt}tT}\ \isavar{gPi}\ \isavar{gSig}\ \isavar{gPlus}\ \isavar{gId}\ \isavar{gFin}\ \isavar{gNat}\ \isavar{gLam}\ \isavar{gApp}\ \isavar{gPair}\ \isavar{gSpl}\ \isavar{gInl}\ \isavar{gInr}\ \isavar{gCase}\ \isavar{gRefl}\ \isavar{gFinEl}\ \isavar{gFinRec}\ \isavar{gZero}\ \isavar{gSuc}\ \isavar{gRec}\ \isavar{A}{\isacharparenright}{\kern0pt}{\isacharparenright}{\kern0pt}}%
}%
\SNIP{Hybrids-Paper-Statements:thm:gml-ok-inst+3-0}{%
\isakeywordONE{thm}\isamarkupfalse%
\ gml{\isacharunderscore}{\kern0pt}ok{\isacharunderscore}{\kern0pt}inst%
\isanewline%
}%
\SNIP{Hybrids-Paper-Statements:thm:gml-ok-inst+3-1}{%
\isa{{\isasymlbrakk}\isaconst{gml{\isacharunderscore}{\kern0pt}fsig}\ \isavar{sS}\ \isavar{sEq}\ \isavar{sMem}\ \isavar{sAll}\ \isavar{W}\ \isavar{HS}\ \isavar{ent}\ \isavar{gPi}\ \isavar{gSig}\ \isavar{gPlus}\ \isavar{gId}\ \isavar{gFin}\ \isavar{gNat}\ \isavar{gLam}\ \isavar{gApp}\ \isavar{gPair}\ \isavar{gSpl}\ \isavar{gInl}\ \isavar{gInr}\ \isavar{gCase}\ \isavar{gRefl}\ \isavar{gFinEl}\ \isavar{gFinRec}\ \isavar{gZero}\ \isavar{gSuc}\ \isavar{gRec}{\isacharsemicolon}{\kern0pt}\ \isaconst{gml{\isacharunderscore}{\kern0pt}jsig{\isachardot}{\kern0pt}gml{\isacharunderscore}{\kern0pt}El}\ \isavar{sS}\ \isavar{sMem}\ \isavar{W}\ \isavar{ent}\ {\isacharparenleft}{\kern0pt}{\isasymlambda}\isabound{{\isasymtau}}\ \isabound{u}\ \isabound{A}{\isachardot}{\kern0pt}\ \isabound{{\isasymtau}}\ {\isasymdownharpoonleft}\ \isaconst{gml{\isacharunderscore}{\kern0pt}fsig{\isachardot}{\kern0pt}gml{\isacharunderscore}{\kern0pt}tT}\ \isavar{gPi}\ \isavar{gSig}\ \isavar{gPlus}\ \isavar{gId}\ \isavar{gFin}\ \isavar{gNat}\ \isavar{gLam}\ \isavar{gApp}\ \isavar{gPair}\ \isavar{gSpl}\ \isavar{gInl}\ \isavar{gInr}\ \isavar{gCase}\ \isavar{gRefl}\ \isavar{gFinEl}\ \isavar{gFinRec}\ \isavar{gZero}\ \isavar{gSuc}\ \isavar{gRec}\ \isabound{A}{\isacharparenright}{\kern0pt}\ {\isacharparenleft}{\kern0pt}{\isasymlambda}\isabound{{\isasymtau}}\ \isabound{u}\ \isabound{a}{\isachardot}{\kern0pt}\ \isabound{{\isasymtau}}\ {\isasymdownharpoonleft}\ \isaconst{gml{\isacharunderscore}{\kern0pt}fsig{\isachardot}{\kern0pt}gml{\isacharunderscore}{\kern0pt}tO}\ \isavar{gPi}\ \isavar{gSig}\ \isavar{gPlus}\ \isavar{gId}\ \isavar{gFin}\ \isavar{gNat}\ \isavar{gLam}\ \isavar{gApp}\ \isavar{gPair}\ \isavar{gSpl}\ \isavar{gInl}\ \isavar{gInr}\ \isavar{gCase}\ \isavar{gRefl}\ \isavar{gFinEl}\ \isavar{gFinRec}\ \isavar{gZero}\ \isavar{gSuc}\ \isavar{gRec}\ \isabound{a}{\isacharparenright}{\kern0pt}\ \isavar{gNat}\ \isavar{gBase}\ \isavar{{\isasymGamma}}\ \isavar{a}\ \isavar{A}{\isacharsemicolon}{\kern0pt}\ \isaconst{gml{\isacharunderscore}{\kern0pt}jsig{\isachardot}{\kern0pt}gml{\isacharunderscore}{\kern0pt}ok}\ \isavar{sS}\ \isavar{sMem}\ \isavar{W}\ \isavar{ent}\ {\isacharparenleft}{\kern0pt}{\isasymlambda}\isabound{{\isasymtau}}\ \isabound{u}\ \isabound{A}{\isachardot}{\kern0pt}\ \isabound{{\isasymtau}}\ {\isasymdownharpoonleft}\ \isaconst{gml{\isacharunderscore}{\kern0pt}fsig{\isachardot}{\kern0pt}gml{\isacharunderscore}{\kern0pt}tT}\ \isavar{gPi}\ \isavar{gSig}\ \isavar{gPlus}\ \isavar{gId}\ \isavar{gFin}\ \isavar{gNat}\ \isavar{gLam}\ \isavar{gApp}\ \isavar{gPair}\ \isavar{gSpl}\ \isavar{gInl}\ \isavar{gInr}\ \isavar{gCase}\ \isavar{gRefl}\ \isavar{gFinEl}\ \isavar{gFinRec}\ \isavar{gZero}\ \isavar{gSuc}\ \isavar{gRec}\ \isabound{A}{\isacharparenright}{\kern0pt}\ \isavar{gNat}\ \isavar{gBase}\ \isavar{{\isasymDelta}}\ \isavar{{\isasymtau}}\ \isavar{{\isasymGamma}}{\isasymrbrakk}\ {\isasymLongrightarrow}\ \isaconst{gml{\isacharunderscore}{\kern0pt}jsig{\isachardot}{\kern0pt}gml{\isacharunderscore}{\kern0pt}ok}\ \isavar{sS}\ \isavar{sMem}\ \isavar{W}\ \isavar{ent}\ {\isacharparenleft}{\kern0pt}{\isasymlambda}\isabound{{\isasymtau}}\ \isabound{u}\ \isabound{A}{\isachardot}{\kern0pt}\ \isabound{{\isasymtau}}\ {\isasymdownharpoonleft}\ \isaconst{gml{\isacharunderscore}{\kern0pt}fsig{\isachardot}{\kern0pt}gml{\isacharunderscore}{\kern0pt}tT}\ \isavar{gPi}\ \isavar{gSig}\ \isavar{gPlus}\ \isavar{gId}\ \isavar{gFin}\ \isavar{gNat}\ \isavar{gLam}\ \isavar{gApp}\ \isavar{gPair}\ \isavar{gSpl}\ \isavar{gInl}\ \isavar{gInr}\ \isavar{gCase}\ \isavar{gRefl}\ \isavar{gFinEl}\ \isavar{gFinRec}\ \isavar{gZero}\ \isavar{gSuc}\ \isavar{gRec}\ \isabound{A}{\isacharparenright}{\kern0pt}\ \isavar{gNat}\ \isavar{gBase}\ \isavar{{\isasymDelta}}\ {\isacharparenleft}{\kern0pt}\isaconst{case{\isacharunderscore}{\kern0pt}nat}\ {\isacharparenleft}{\kern0pt}\isavar{{\isasymtau}}\ {\isasymdownharpoonleft}\ \isaconst{gml{\isacharunderscore}{\kern0pt}fsig{\isachardot}{\kern0pt}gml{\isacharunderscore}{\kern0pt}tO}\ \isavar{gPi}\ \isavar{gSig}\ \isavar{gPlus}\ \isavar{gId}\ \isavar{gFin}\ \isavar{gNat}\ \isavar{gLam}\ \isavar{gApp}\ \isavar{gPair}\ \isavar{gSpl}\ \isavar{gInl}\ \isavar{gInr}\ \isavar{gCase}\ \isavar{gRefl}\ \isavar{gFinEl}\ \isavar{gFinRec}\ \isavar{gZero}\ \isavar{gSuc}\ \isavar{gRec}\ \isavar{a}{\isacharparenright}{\kern0pt}\ \isavar{{\isasymtau}}{\isacharparenright}{\kern0pt}\ {\isacharparenleft}{\kern0pt}\isavar{A}\ {\isacharhash}{\kern0pt}\ \isavar{{\isasymGamma}}{\isacharparenright}{\kern0pt}}%
}%
\SNIP{Hybrids-Paper-Statements:thm:gml-ok-tl+3-0}{%
\isakeywordONE{thm}\isamarkupfalse%
\ gml{\isacharunderscore}{\kern0pt}ok{\isacharunderscore}{\kern0pt}tl%
\isanewline%
}%
\SNIP{Hybrids-Paper-Statements:thm:gml-ok-tl+3-1}{%
\isa{{\isasymlbrakk}\isaconst{gml{\isacharunderscore}{\kern0pt}fsig}\ \isavar{sS}\ \isavar{sEq}\ \isavar{sMem}\ \isavar{sAll}\ \isavar{W}\ \isavar{HS}\ \isavar{ent}\ \isavar{gPi}\ \isavar{gSig}\ \isavar{gPlus}\ \isavar{gId}\ \isavar{gFin}\ \isavar{gNat}\ \isavar{gLam}\ \isavar{gApp}\ \isavar{gPair}\ \isavar{gSpl}\ \isavar{gInl}\ \isavar{gInr}\ \isavar{gCase}\ \isavar{gRefl}\ \isavar{gFinEl}\ \isavar{gFinRec}\ \isavar{gZero}\ \isavar{gSuc}\ \isavar{gRec}{\isacharsemicolon}{\kern0pt}\ \isaconst{gml{\isacharunderscore}{\kern0pt}jsig{\isachardot}{\kern0pt}gml{\isacharunderscore}{\kern0pt}ok}\ \isavar{sS}\ \isavar{sMem}\ \isavar{W}\ \isavar{ent}\ {\isacharparenleft}{\kern0pt}{\isasymlambda}\isabound{{\isasymtau}}\ \isabound{u}\ \isabound{A}{\isachardot}{\kern0pt}\ \isabound{{\isasymtau}}\ {\isasymdownharpoonleft}\ \isaconst{gml{\isacharunderscore}{\kern0pt}fsig{\isachardot}{\kern0pt}gml{\isacharunderscore}{\kern0pt}tT}\ \isavar{gPi}\ \isavar{gSig}\ \isavar{gPlus}\ \isavar{gId}\ \isavar{gFin}\ \isavar{gNat}\ \isavar{gLam}\ \isavar{gApp}\ \isavar{gPair}\ \isavar{gSpl}\ \isavar{gInl}\ \isavar{gInr}\ \isavar{gCase}\ \isavar{gRefl}\ \isavar{gFinEl}\ \isavar{gFinRec}\ \isavar{gZero}\ \isavar{gSuc}\ \isavar{gRec}\ \isabound{A}{\isacharparenright}{\kern0pt}\ \isavar{gNat}\ \isavar{gBase}\ \isavar{{\isasymDelta}}\ \isavar{{\isasymtau}}\ {\isacharparenleft}{\kern0pt}\isavar{A}\ {\isacharhash}{\kern0pt}\ \isavar{{\isasymGamma}}{\isacharparenright}{\kern0pt}{\isasymrbrakk}\ {\isasymLongrightarrow}\ \isaconst{gml{\isacharunderscore}{\kern0pt}jsig{\isachardot}{\kern0pt}gml{\isacharunderscore}{\kern0pt}ok}\ \isavar{sS}\ \isavar{sMem}\ \isavar{W}\ \isavar{ent}\ {\isacharparenleft}{\kern0pt}{\isasymlambda}\isabound{{\isasymtau}}\ \isabound{u}\ \isabound{A}{\isachardot}{\kern0pt}\ \isabound{{\isasymtau}}\ {\isasymdownharpoonleft}\ \isaconst{gml{\isacharunderscore}{\kern0pt}fsig{\isachardot}{\kern0pt}gml{\isacharunderscore}{\kern0pt}tT}\ \isavar{gPi}\ \isavar{gSig}\ \isavar{gPlus}\ \isavar{gId}\ \isavar{gFin}\ \isavar{gNat}\ \isavar{gLam}\ \isavar{gApp}\ \isavar{gPair}\ \isavar{gSpl}\ \isavar{gInl}\ \isavar{gInr}\ \isavar{gCase}\ \isavar{gRefl}\ \isavar{gFinEl}\ \isavar{gFinRec}\ \isavar{gZero}\ \isavar{gSuc}\ \isavar{gRec}\ \isabound{A}{\isacharparenright}{\kern0pt}\ \isavar{gNat}\ \isavar{gBase}\ \isavar{{\isasymDelta}}\ {\isacharparenleft}{\kern0pt}{\isasymlambda}\isabound{i}{\isachardot}{\kern0pt}\ \isavar{{\isasymtau}}\ {\isacharparenleft}{\kern0pt}\isaconst{Suc}\ \isabound{i}{\isacharparenright}{\kern0pt}{\isacharparenright}{\kern0pt}\ \isavar{{\isasymGamma}}}%
}%
\SNIP{Hybrids-Paper-Statements:thm:gml-s-eqMorEl+3-0}{%
\isakeywordONE{thm}\isamarkupfalse%
\ gml{\isacharunderscore}{\kern0pt}s{\isacharunderscore}{\kern0pt}eqMorEl%
\isanewline%
}%
\SNIP{Hybrids-Paper-Statements:thm:gml-s-eqMorEl+3-1}{%
\isa{{\isasymlbrakk}\isaconst{gml{\isacharunderscore}{\kern0pt}fsig}\ \isavar{sS}\ \isavar{sEq}\ \isavar{sMem}\ \isavar{sAll}\ \isavar{W}\ \isavar{HS}\ \isavar{ent}\ \isavar{gPi}\ \isavar{gSig}\ \isavar{gPlus}\ \isavar{gId}\ \isavar{gFin}\ \isavar{gNat}\ \isavar{gLam}\ \isavar{gApp}\ \isavar{gPair}\ \isavar{gSpl}\ \isavar{gInl}\ \isavar{gInr}\ \isavar{gCase}\ \isavar{gRefl}\ \isavar{gFinEl}\ \isavar{gFinRec}\ \isavar{gZero}\ \isavar{gSuc}\ \isavar{gRec}{\isacharsemicolon}{\kern0pt}\ \isaconst{gml{\isacharunderscore}{\kern0pt}jsig{\isachardot}{\kern0pt}gml{\isacharunderscore}{\kern0pt}El}\ \isavar{sS}\ \isavar{sMem}\ \isavar{W}\ \isavar{ent}\ {\isacharparenleft}{\kern0pt}{\isasymlambda}\isabound{{\isasymtau}}\ \isabound{u}\ \isabound{A}{\isachardot}{\kern0pt}\ \isabound{{\isasymtau}}\ {\isasymdownharpoonleft}\ \isaconst{gml{\isacharunderscore}{\kern0pt}fsig{\isachardot}{\kern0pt}gml{\isacharunderscore}{\kern0pt}tT}\ \isavar{gPi}\ \isavar{gSig}\ \isavar{gPlus}\ \isavar{gId}\ \isavar{gFin}\ \isavar{gNat}\ \isavar{gLam}\ \isavar{gApp}\ \isavar{gPair}\ \isavar{gSpl}\ \isavar{gInl}\ \isavar{gInr}\ \isavar{gCase}\ \isavar{gRefl}\ \isavar{gFinEl}\ \isavar{gFinRec}\ \isavar{gZero}\ \isavar{gSuc}\ \isavar{gRec}\ \isabound{A}{\isacharparenright}{\kern0pt}\ {\isacharparenleft}{\kern0pt}{\isasymlambda}\isabound{{\isasymtau}}\ \isabound{u}\ \isabound{a}{\isachardot}{\kern0pt}\ \isabound{{\isasymtau}}\ {\isasymdownharpoonleft}\ \isaconst{gml{\isacharunderscore}{\kern0pt}fsig{\isachardot}{\kern0pt}gml{\isacharunderscore}{\kern0pt}tO}\ \isavar{gPi}\ \isavar{gSig}\ \isavar{gPlus}\ \isavar{gId}\ \isavar{gFin}\ \isavar{gNat}\ \isavar{gLam}\ \isavar{gApp}\ \isavar{gPair}\ \isavar{gSpl}\ \isavar{gInl}\ \isavar{gInr}\ \isavar{gCase}\ \isavar{gRefl}\ \isavar{gFinEl}\ \isavar{gFinRec}\ \isavar{gZero}\ \isavar{gSuc}\ \isavar{gRec}\ \isabound{a}{\isacharparenright}{\kern0pt}\ \isavar{gNat}\ \isavar{gBase}\ \isavar{{\isasymGamma}}\ \isavar{b}\ \isavar{B}{\isacharsemicolon}{\kern0pt}\ \isavar{k}\ {\isasymle}\ \isaconst{length}\ \isavar{{\isasymGamma}}{\isacharsemicolon}{\kern0pt}\ \isaconst{gml{\isacharunderscore}{\kern0pt}jsig{\isachardot}{\kern0pt}gml{\isacharunderscore}{\kern0pt}Mor}\ \isavar{sS}\ \isavar{sMem}\ \isavar{W}\ \isavar{ent}\ {\isacharparenleft}{\kern0pt}{\isasymlambda}\isabound{{\isasymtau}}\ \isabound{u}\ \isabound{A}{\isachardot}{\kern0pt}\ \isabound{{\isasymtau}}\ {\isasymdownharpoonleft}\ \isaconst{gml{\isacharunderscore}{\kern0pt}fsig{\isachardot}{\kern0pt}gml{\isacharunderscore}{\kern0pt}tT}\ \isavar{gPi}\ \isavar{gSig}\ \isavar{gPlus}\ \isavar{gId}\ \isavar{gFin}\ \isavar{gNat}\ \isavar{gLam}\ \isavar{gApp}\ \isavar{gPair}\ \isavar{gSpl}\ \isavar{gInl}\ \isavar{gInr}\ \isavar{gCase}\ \isavar{gRefl}\ \isavar{gFinEl}\ \isavar{gFinRec}\ \isavar{gZero}\ \isavar{gSuc}\ \isavar{gRec}\ \isabound{A}{\isacharparenright}{\kern0pt}\ {\isacharparenleft}{\kern0pt}{\isasymlambda}\isabound{{\isasymtau}}\ \isabound{u}\ \isabound{a}{\isachardot}{\kern0pt}\ \isabound{{\isasymtau}}\ {\isasymdownharpoonleft}\ \isaconst{gml{\isacharunderscore}{\kern0pt}fsig{\isachardot}{\kern0pt}gml{\isacharunderscore}{\kern0pt}tO}\ \isavar{gPi}\ \isavar{gSig}\ \isavar{gPlus}\ \isavar{gId}\ \isavar{gFin}\ \isavar{gNat}\ \isavar{gLam}\ \isavar{gApp}\ \isavar{gPair}\ \isavar{gSpl}\ \isavar{gInl}\ \isavar{gInr}\ \isavar{gCase}\ \isavar{gRefl}\ \isavar{gFinEl}\ \isavar{gFinRec}\ \isavar{gZero}\ \isavar{gSuc}\ \isavar{gRec}\ \isabound{a}{\isacharparenright}{\kern0pt}\ \isavar{gNat}\ \isavar{gBase}\ \isavar{{\isasymDelta}}\ {\isacharparenleft}{\kern0pt}{\isasymlambda}\isabound{i}{\isachardot}{\kern0pt}\ \isavar{{\isasymsigma}}\ {\isacharparenleft}{\kern0pt}\isavar{k}\ {\isacharplus}{\kern0pt}\ \isabound{i}{\isacharparenright}{\kern0pt}{\isacharparenright}{\kern0pt}\ {\isacharparenleft}{\kern0pt}\isaconst{drop}\ \isavar{k}\ \isavar{{\isasymGamma}}{\isacharparenright}{\kern0pt}{\isacharsemicolon}{\kern0pt}\ {\isasymAnd}\isabound{i}{\isachardot}{\kern0pt}\ \isaconst{Suc}\ \isabound{i}\ {\isacharless}{\kern0pt}\ \isavar{k}\ {\isasymLongrightarrow}\ \isaconst{gml{\isacharunderscore}{\kern0pt}jsig{\isachardot}{\kern0pt}gml{\isacharunderscore}{\kern0pt}Ty}\ \isavar{sS}\ \isavar{sMem}\ \isavar{W}\ \isavar{ent}\ {\isacharparenleft}{\kern0pt}{\isasymlambda}\isabound{{\isasymtau}}\ \isabound{u}\ \isabound{A}{\isachardot}{\kern0pt}\ \isabound{{\isasymtau}}\ {\isasymdownharpoonleft}\ \isaconst{gml{\isacharunderscore}{\kern0pt}fsig{\isachardot}{\kern0pt}gml{\isacharunderscore}{\kern0pt}tT}\ \isavar{gPi}\ \isavar{gSig}\ \isavar{gPlus}\ \isavar{gId}\ \isavar{gFin}\ \isavar{gNat}\ \isavar{gLam}\ \isavar{gApp}\ \isavar{gPair}\ \isavar{gSpl}\ \isavar{gInl}\ \isavar{gInr}\ \isavar{gCase}\ \isavar{gRefl}\ \isavar{gFinEl}\ \isavar{gFinRec}\ \isavar{gZero}\ \isavar{gSuc}\ \isavar{gRec}\ \isabound{A}{\isacharparenright}{\kern0pt}\ \isavar{gNat}\ \isavar{gBase}\ {\isacharparenleft}{\kern0pt}\isaconst{drop}\ {\isacharparenleft}{\kern0pt}\isaconst{Suc}\ \isabound{i}{\isacharparenright}{\kern0pt}\ \isavar{{\isasymGamma}}{\isacharparenright}{\kern0pt}\ {\isacharparenleft}{\kern0pt}\isavar{{\isasymGamma}}\ {\isacharbang}{\kern0pt}\ \isabound{i}{\isacharparenright}{\kern0pt}{\isacharsemicolon}{\kern0pt}\ {\isasymAnd}\isabound{i}{\isachardot}{\kern0pt}\ \isabound{i}\ {\isacharless}{\kern0pt}\ \isavar{k}\ {\isasymLongrightarrow}\ \isaconst{gml{\isacharunderscore}{\kern0pt}jsig{\isachardot}{\kern0pt}gml{\isacharunderscore}{\kern0pt}ElEq}\ \isavar{sS}\ \isavar{sEq}\ \isavar{sMem}\ \isavar{W}\ \isavar{ent}\ {\isacharparenleft}{\kern0pt}{\isasymlambda}\isabound{{\isasymtau}}\ \isabound{u}\ \isabound{A}{\isachardot}{\kern0pt}\ \isabound{{\isasymtau}}\ {\isasymdownharpoonleft}\ \isaconst{gml{\isacharunderscore}{\kern0pt}fsig{\isachardot}{\kern0pt}gml{\isacharunderscore}{\kern0pt}tT}\ \isavar{gPi}\ \isavar{gSig}\ \isavar{gPlus}\ \isavar{gId}\ \isavar{gFin}\ \isavar{gNat}\ \isavar{gLam}\ \isavar{gApp}\ \isavar{gPair}\ \isavar{gSpl}\ \isavar{gInl}\ \isavar{gInr}\ \isavar{gCase}\ \isavar{gRefl}\ \isavar{gFinEl}\ \isavar{gFinRec}\ \isavar{gZero}\ \isavar{gSuc}\ \isavar{gRec}\ \isabound{A}{\isacharparenright}{\kern0pt}\ {\isacharparenleft}{\kern0pt}{\isasymlambda}\isabound{{\isasymtau}}\ \isabound{u}\ \isabound{a}{\isachardot}{\kern0pt}\ \isabound{{\isasymtau}}\ {\isasymdownharpoonleft}\ \isaconst{gml{\isacharunderscore}{\kern0pt}fsig{\isachardot}{\kern0pt}gml{\isacharunderscore}{\kern0pt}tO}\ \isavar{gPi}\ \isavar{gSig}\ \isavar{gPlus}\ \isavar{gId}\ \isavar{gFin}\ \isavar{gNat}\ \isavar{gLam}\ \isavar{gApp}\ \isavar{gPair}\ \isavar{gSpl}\ \isavar{gInl}\ \isavar{gInr}\ \isavar{gCase}\ \isavar{gRefl}\ \isavar{gFinEl}\ \isavar{gFinRec}\ \isavar{gZero}\ \isavar{gSuc}\ \isavar{gRec}\ \isabound{a}{\isacharparenright}{\kern0pt}\ \isavar{gNat}\ \isavar{gBase}\ \isavar{{\isasymDelta}}\ {\isacharparenleft}{\kern0pt}\isavar{{\isasymsigma}}\ \isabound{i}{\isacharparenright}{\kern0pt}\ {\isacharparenleft}{\kern0pt}\isavar{{\isasymsigma}{\isacharprime}{\kern0pt}}\ \isabound{i}{\isacharparenright}{\kern0pt}\ {\isacharparenleft}{\kern0pt}\isaconst{gml{\isacharunderscore}{\kern0pt}subT}\ {\isacharparenleft}{\kern0pt}{\isasymlambda}\isabound{j}{\isachardot}{\kern0pt}\ \isavar{{\isasymsigma}}\ {\isacharparenleft}{\kern0pt}\isaconst{Suc}\ {\isacharparenleft}{\kern0pt}\isabound{i}\ {\isacharplus}{\kern0pt}\ \isabound{j}{\isacharparenright}{\kern0pt}{\isacharparenright}{\kern0pt}{\isacharparenright}{\kern0pt}\ {\isacharparenleft}{\kern0pt}\isavar{{\isasymGamma}}\ {\isacharbang}{\kern0pt}\ \isabound{i}{\isacharparenright}{\kern0pt}{\isacharparenright}{\kern0pt}{\isacharsemicolon}{\kern0pt}\ {\isasymAnd}\isabound{i}{\isachardot}{\kern0pt}\ \isavar{k}\ {\isasymle}\ \isabound{i}\ {\isasymLongrightarrow}\ \isavar{{\isasymsigma}{\isacharprime}{\kern0pt}}\ \isabound{i}\ {\isacharequal}{\kern0pt}\ \isavar{{\isasymsigma}}\ \isabound{i}{\isasymrbrakk}\ {\isasymLongrightarrow}\ \isaconst{gml{\isacharunderscore}{\kern0pt}jsig{\isachardot}{\kern0pt}gml{\isacharunderscore}{\kern0pt}ElEq}\ \isavar{sS}\ \isavar{sEq}\ \isavar{sMem}\ \isavar{W}\ \isavar{ent}\ {\isacharparenleft}{\kern0pt}{\isasymlambda}\isabound{{\isasymtau}}\ \isabound{u}\ \isabound{A}{\isachardot}{\kern0pt}\ \isabound{{\isasymtau}}\ {\isasymdownharpoonleft}\ \isaconst{gml{\isacharunderscore}{\kern0pt}fsig{\isachardot}{\kern0pt}gml{\isacharunderscore}{\kern0pt}tT}\ \isavar{gPi}\ \isavar{gSig}\ \isavar{gPlus}\ \isavar{gId}\ \isavar{gFin}\ \isavar{gNat}\ \isavar{gLam}\ \isavar{gApp}\ \isavar{gPair}\ \isavar{gSpl}\ \isavar{gInl}\ \isavar{gInr}\ \isavar{gCase}\ \isavar{gRefl}\ \isavar{gFinEl}\ \isavar{gFinRec}\ \isavar{gZero}\ \isavar{gSuc}\ \isavar{gRec}\ \isabound{A}{\isacharparenright}{\kern0pt}\ {\isacharparenleft}{\kern0pt}{\isasymlambda}\isabound{{\isasymtau}}\ \isabound{u}\ \isabound{a}{\isachardot}{\kern0pt}\ \isabound{{\isasymtau}}\ {\isasymdownharpoonleft}\ \isaconst{gml{\isacharunderscore}{\kern0pt}fsig{\isachardot}{\kern0pt}gml{\isacharunderscore}{\kern0pt}tO}\ \isavar{gPi}\ \isavar{gSig}\ \isavar{gPlus}\ \isavar{gId}\ \isavar{gFin}\ \isavar{gNat}\ \isavar{gLam}\ \isavar{gApp}\ \isavar{gPair}\ \isavar{gSpl}\ \isavar{gInl}\ \isavar{gInr}\ \isavar{gCase}\ \isavar{gRefl}\ \isavar{gFinEl}\ \isavar{gFinRec}\ \isavar{gZero}\ \isavar{gSuc}\ \isavar{gRec}\ \isabound{a}{\isacharparenright}{\kern0pt}\ \isavar{gNat}\ \isavar{gBase}\ \isavar{{\isasymDelta}}\ {\isacharparenleft}{\kern0pt}\isaconst{gml{\isacharunderscore}{\kern0pt}subO}\ \isavar{{\isasymsigma}}\ \isavar{b}{\isacharparenright}{\kern0pt}\ {\isacharparenleft}{\kern0pt}\isaconst{gml{\isacharunderscore}{\kern0pt}subO}\ \isavar{{\isasymsigma}{\isacharprime}{\kern0pt}}\ \isavar{b}{\isacharparenright}{\kern0pt}\ {\isacharparenleft}{\kern0pt}\isaconst{gml{\isacharunderscore}{\kern0pt}subT}\ \isavar{{\isasymsigma}}\ \isavar{B}{\isacharparenright}{\kern0pt}}%
}%
\SNIP{Hybrids-Paper-Statements:thm:gml-s-hyp+3-0}{%
\isakeywordONE{thm}\isamarkupfalse%
\ gml{\isacharunderscore}{\kern0pt}s{\isacharunderscore}{\kern0pt}hyp%
\isanewline%
}%
\SNIP{Hybrids-Paper-Statements:thm:gml-s-hyp+3-1}{%
\isa{{\isasymlbrakk}\isaconst{gml{\isacharunderscore}{\kern0pt}fsig}\ \isavar{sS}\ \isavar{sEq}\ \isavar{sMem}\ \isavar{sAll}\ \isavar{W}\ \isavar{HS}\ \isavar{ent}\ \isavar{gPi}\ \isavar{gSig}\ \isavar{gPlus}\ \isavar{gId}\ \isavar{gFin}\ \isavar{gNat}\ \isavar{gLam}\ \isavar{gApp}\ \isavar{gPair}\ \isavar{gSpl}\ \isavar{gInl}\ \isavar{gInr}\ \isavar{gCase}\ \isavar{gRefl}\ \isavar{gFinEl}\ \isavar{gFinRec}\ \isavar{gZero}\ \isavar{gSuc}\ \isavar{gRec}{\isacharsemicolon}{\kern0pt}\ \isaconst{gml{\isacharunderscore}{\kern0pt}jsig{\isachardot}{\kern0pt}gml{\isacharunderscore}{\kern0pt}Ty}\ \isavar{sS}\ \isavar{sMem}\ \isavar{W}\ \isavar{ent}\ {\isacharparenleft}{\kern0pt}{\isasymlambda}\isabound{{\isasymtau}}\ \isabound{u}\ \isabound{A}{\isachardot}{\kern0pt}\ \isabound{{\isasymtau}}\ {\isasymdownharpoonleft}\ \isaconst{gml{\isacharunderscore}{\kern0pt}fsig{\isachardot}{\kern0pt}gml{\isacharunderscore}{\kern0pt}tT}\ \isavar{gPi}\ \isavar{gSig}\ \isavar{gPlus}\ \isavar{gId}\ \isavar{gFin}\ \isavar{gNat}\ \isavar{gLam}\ \isavar{gApp}\ \isavar{gPair}\ \isavar{gSpl}\ \isavar{gInl}\ \isavar{gInr}\ \isavar{gCase}\ \isavar{gRefl}\ \isavar{gFinEl}\ \isavar{gFinRec}\ \isavar{gZero}\ \isavar{gSuc}\ \isavar{gRec}\ \isabound{A}{\isacharparenright}{\kern0pt}\ \isavar{gNat}\ \isavar{gBase}\ \isavar{{\isasymGamma}}\ \isavar{A}{\isasymrbrakk}\ {\isasymLongrightarrow}\ \isaconst{gml{\isacharunderscore}{\kern0pt}jsig{\isachardot}{\kern0pt}gml{\isacharunderscore}{\kern0pt}El}\ \isavar{sS}\ \isavar{sMem}\ \isavar{W}\ \isavar{ent}\ {\isacharparenleft}{\kern0pt}{\isasymlambda}\isabound{{\isasymtau}}\ \isabound{u}\ \isabound{A}{\isachardot}{\kern0pt}\ \isabound{{\isasymtau}}\ {\isasymdownharpoonleft}\ \isaconst{gml{\isacharunderscore}{\kern0pt}fsig{\isachardot}{\kern0pt}gml{\isacharunderscore}{\kern0pt}tT}\ \isavar{gPi}\ \isavar{gSig}\ \isavar{gPlus}\ \isavar{gId}\ \isavar{gFin}\ \isavar{gNat}\ \isavar{gLam}\ \isavar{gApp}\ \isavar{gPair}\ \isavar{gSpl}\ \isavar{gInl}\ \isavar{gInr}\ \isavar{gCase}\ \isavar{gRefl}\ \isavar{gFinEl}\ \isavar{gFinRec}\ \isavar{gZero}\ \isavar{gSuc}\ \isavar{gRec}\ \isabound{A}{\isacharparenright}{\kern0pt}\ {\isacharparenleft}{\kern0pt}{\isasymlambda}\isabound{{\isasymtau}}\ \isabound{u}\ \isabound{a}{\isachardot}{\kern0pt}\ \isabound{{\isasymtau}}\ {\isasymdownharpoonleft}\ \isaconst{gml{\isacharunderscore}{\kern0pt}fsig{\isachardot}{\kern0pt}gml{\isacharunderscore}{\kern0pt}tO}\ \isavar{gPi}\ \isavar{gSig}\ \isavar{gPlus}\ \isavar{gId}\ \isavar{gFin}\ \isavar{gNat}\ \isavar{gLam}\ \isavar{gApp}\ \isavar{gPair}\ \isavar{gSpl}\ \isavar{gInl}\ \isavar{gInr}\ \isavar{gCase}\ \isavar{gRefl}\ \isavar{gFinEl}\ \isavar{gFinRec}\ \isavar{gZero}\ \isavar{gSuc}\ \isavar{gRec}\ \isabound{a}{\isacharparenright}{\kern0pt}\ \isavar{gNat}\ \isavar{gBase}\ {\isacharparenleft}{\kern0pt}\isavar{A}\ {\isacharhash}{\kern0pt}\ \isavar{{\isasymGamma}}{\isacharparenright}{\kern0pt}\ {\isacharparenleft}{\kern0pt}\isaconst{gmlV}\ {\isadigit{0}}{\isacharparenright}{\kern0pt}\ {\isacharparenleft}{\kern0pt}\isaconst{gml{\isacharunderscore}{\kern0pt}liftT}\ \isavar{A}{\isacharparenright}{\kern0pt}}%
}%
\SNIP{Hybrids-Paper-Statements:context:gml-fpi+1-0}{%
\isakeywordONE{context}\isamarkupfalse%
\ gml{\isacharunderscore}{\kern0pt}fpi%
}%
\SNIP{Hybrids-Paper-Statements:thm:gml-s-appE+3-0}{%
\isakeywordONE{thm}\isamarkupfalse%
\ gml{\isacharunderscore}{\kern0pt}s{\isacharunderscore}{\kern0pt}appE%
\isanewline%
}%
\SNIP{Hybrids-Paper-Statements:thm:gml-s-appE+3-1}{%
\isa{{\isasymlbrakk}\isaconst{gml{\isacharunderscore}{\kern0pt}fpi}\ \isavar{sS}\ \isavar{sEq}\ \isavar{sMem}\ \isavar{sAll}\ \isavar{W}\ \isavar{HS}\ \isavar{ent}\ \isavar{gPi}\ \isavar{gSig}\ \isavar{gPlus}\ \isavar{gId}\ \isavar{gFin}\ \isavar{gNat}\ \isavar{gLam}\ \isavar{gApp}\ \isavar{gPair}\ \isavar{gSpl}\ \isavar{gInl}\ \isavar{gInr}\ \isavar{gCase}\ \isavar{gRefl}\ \isavar{gFinEl}\ \isavar{gFinRec}\ \isavar{gZero}\ \isavar{gSuc}\ \isavar{gRec}{\isacharsemicolon}{\kern0pt}\ \isaconst{gml{\isacharunderscore}{\kern0pt}jsig{\isachardot}{\kern0pt}gml{\isacharunderscore}{\kern0pt}Ty}\ \isavar{sS}\ \isavar{sMem}\ \isavar{W}\ \isavar{ent}\ {\isacharparenleft}{\kern0pt}{\isasymlambda}\isabound{{\isasymtau}}\ \isabound{u}\ \isabound{A}{\isachardot}{\kern0pt}\ \isabound{{\isasymtau}}\ {\isasymdownharpoonleft}\ \isaconst{gml{\isacharunderscore}{\kern0pt}fsig{\isachardot}{\kern0pt}gml{\isacharunderscore}{\kern0pt}tT}\ \isavar{gPi}\ \isavar{gSig}\ \isavar{gPlus}\ \isavar{gId}\ \isavar{gFin}\ \isavar{gNat}\ \isavar{gLam}\ \isavar{gApp}\ \isavar{gPair}\ \isavar{gSpl}\ \isavar{gInl}\ \isavar{gInr}\ \isavar{gCase}\ \isavar{gRefl}\ \isavar{gFinEl}\ \isavar{gFinRec}\ \isavar{gZero}\ \isavar{gSuc}\ \isavar{gRec}\ \isabound{A}{\isacharparenright}{\kern0pt}\ \isavar{gNat}\ \isavar{gBase}\ {\isacharparenleft}{\kern0pt}\isavar{A}\ {\isacharhash}{\kern0pt}\ \isavar{{\isasymGamma}}{\isacharparenright}{\kern0pt}\ \isavar{B}{\isacharsemicolon}{\kern0pt}\ \isaconst{gml{\isacharunderscore}{\kern0pt}jsig{\isachardot}{\kern0pt}gml{\isacharunderscore}{\kern0pt}El}\ \isavar{sS}\ \isavar{sMem}\ \isavar{W}\ \isavar{ent}\ {\isacharparenleft}{\kern0pt}{\isasymlambda}\isabound{{\isasymtau}}\ \isabound{u}\ \isabound{A}{\isachardot}{\kern0pt}\ \isabound{{\isasymtau}}\ {\isasymdownharpoonleft}\ \isaconst{gml{\isacharunderscore}{\kern0pt}fsig{\isachardot}{\kern0pt}gml{\isacharunderscore}{\kern0pt}tT}\ \isavar{gPi}\ \isavar{gSig}\ \isavar{gPlus}\ \isavar{gId}\ \isavar{gFin}\ \isavar{gNat}\ \isavar{gLam}\ \isavar{gApp}\ \isavar{gPair}\ \isavar{gSpl}\ \isavar{gInl}\ \isavar{gInr}\ \isavar{gCase}\ \isavar{gRefl}\ \isavar{gFinEl}\ \isavar{gFinRec}\ \isavar{gZero}\ \isavar{gSuc}\ \isavar{gRec}\ \isabound{A}{\isacharparenright}{\kern0pt}\ {\isacharparenleft}{\kern0pt}{\isasymlambda}\isabound{{\isasymtau}}\ \isabound{u}\ \isabound{a}{\isachardot}{\kern0pt}\ \isabound{{\isasymtau}}\ {\isasymdownharpoonleft}\ \isaconst{gml{\isacharunderscore}{\kern0pt}fsig{\isachardot}{\kern0pt}gml{\isacharunderscore}{\kern0pt}tO}\ \isavar{gPi}\ \isavar{gSig}\ \isavar{gPlus}\ \isavar{gId}\ \isavar{gFin}\ \isavar{gNat}\ \isavar{gLam}\ \isavar{gApp}\ \isavar{gPair}\ \isavar{gSpl}\ \isavar{gInl}\ \isavar{gInr}\ \isavar{gCase}\ \isavar{gRefl}\ \isavar{gFinEl}\ \isavar{gFinRec}\ \isavar{gZero}\ \isavar{gSuc}\ \isavar{gRec}\ \isabound{a}{\isacharparenright}{\kern0pt}\ \isavar{gNat}\ \isavar{gBase}\ \isavar{{\isasymGamma}}\ \isavar{f}\ {\isacharparenleft}{\kern0pt}\isaconst{gmlPi}\ \isavar{A}\ \isavar{B}{\isacharparenright}{\kern0pt}{\isacharsemicolon}{\kern0pt}\ \isaconst{gml{\isacharunderscore}{\kern0pt}jsig{\isachardot}{\kern0pt}gml{\isacharunderscore}{\kern0pt}El}\ \isavar{sS}\ \isavar{sMem}\ \isavar{W}\ \isavar{ent}\ {\isacharparenleft}{\kern0pt}{\isasymlambda}\isabound{{\isasymtau}}\ \isabound{u}\ \isabound{A}{\isachardot}{\kern0pt}\ \isabound{{\isasymtau}}\ {\isasymdownharpoonleft}\ \isaconst{gml{\isacharunderscore}{\kern0pt}fsig{\isachardot}{\kern0pt}gml{\isacharunderscore}{\kern0pt}tT}\ \isavar{gPi}\ \isavar{gSig}\ \isavar{gPlus}\ \isavar{gId}\ \isavar{gFin}\ \isavar{gNat}\ \isavar{gLam}\ \isavar{gApp}\ \isavar{gPair}\ \isavar{gSpl}\ \isavar{gInl}\ \isavar{gInr}\ \isavar{gCase}\ \isavar{gRefl}\ \isavar{gFinEl}\ \isavar{gFinRec}\ \isavar{gZero}\ \isavar{gSuc}\ \isavar{gRec}\ \isabound{A}{\isacharparenright}{\kern0pt}\ {\isacharparenleft}{\kern0pt}{\isasymlambda}\isabound{{\isasymtau}}\ \isabound{u}\ \isabound{a}{\isachardot}{\kern0pt}\ \isabound{{\isasymtau}}\ {\isasymdownharpoonleft}\ \isaconst{gml{\isacharunderscore}{\kern0pt}fsig{\isachardot}{\kern0pt}gml{\isacharunderscore}{\kern0pt}tO}\ \isavar{gPi}\ \isavar{gSig}\ \isavar{gPlus}\ \isavar{gId}\ \isavar{gFin}\ \isavar{gNat}\ \isavar{gLam}\ \isavar{gApp}\ \isavar{gPair}\ \isavar{gSpl}\ \isavar{gInl}\ \isavar{gInr}\ \isavar{gCase}\ \isavar{gRefl}\ \isavar{gFinEl}\ \isavar{gFinRec}\ \isavar{gZero}\ \isavar{gSuc}\ \isavar{gRec}\ \isabound{a}{\isacharparenright}{\kern0pt}\ \isavar{gNat}\ \isavar{gBase}\ \isavar{{\isasymGamma}}\ \isavar{a}\ \isavar{A}{\isasymrbrakk}\ {\isasymLongrightarrow}\ \isaconst{gml{\isacharunderscore}{\kern0pt}jsig{\isachardot}{\kern0pt}gml{\isacharunderscore}{\kern0pt}El}\ \isavar{sS}\ \isavar{sMem}\ \isavar{W}\ \isavar{ent}\ {\isacharparenleft}{\kern0pt}{\isasymlambda}\isabound{{\isasymtau}}\ \isabound{u}\ \isabound{A}{\isachardot}{\kern0pt}\ \isabound{{\isasymtau}}\ {\isasymdownharpoonleft}\ \isaconst{gml{\isacharunderscore}{\kern0pt}fsig{\isachardot}{\kern0pt}gml{\isacharunderscore}{\kern0pt}tT}\ \isavar{gPi}\ \isavar{gSig}\ \isavar{gPlus}\ \isavar{gId}\ \isavar{gFin}\ \isavar{gNat}\ \isavar{gLam}\ \isavar{gApp}\ \isavar{gPair}\ \isavar{gSpl}\ \isavar{gInl}\ \isavar{gInr}\ \isavar{gCase}\ \isavar{gRefl}\ \isavar{gFinEl}\ \isavar{gFinRec}\ \isavar{gZero}\ \isavar{gSuc}\ \isavar{gRec}\ \isabound{A}{\isacharparenright}{\kern0pt}\ {\isacharparenleft}{\kern0pt}{\isasymlambda}\isabound{{\isasymtau}}\ \isabound{u}\ \isabound{a}{\isachardot}{\kern0pt}\ \isabound{{\isasymtau}}\ {\isasymdownharpoonleft}\ \isaconst{gml{\isacharunderscore}{\kern0pt}fsig{\isachardot}{\kern0pt}gml{\isacharunderscore}{\kern0pt}tO}\ \isavar{gPi}\ \isavar{gSig}\ \isavar{gPlus}\ \isavar{gId}\ \isavar{gFin}\ \isavar{gNat}\ \isavar{gLam}\ \isavar{gApp}\ \isavar{gPair}\ \isavar{gSpl}\ \isavar{gInl}\ \isavar{gInr}\ \isavar{gCase}\ \isavar{gRefl}\ \isavar{gFinEl}\ \isavar{gFinRec}\ \isavar{gZero}\ \isavar{gSuc}\ \isavar{gRec}\ \isabound{a}{\isacharparenright}{\kern0pt}\ \isavar{gNat}\ \isavar{gBase}\ \isavar{{\isasymGamma}}\ {\isacharparenleft}{\kern0pt}\isaconst{gmlApp}\ \isavar{f}\ \isavar{a}{\isacharparenright}{\kern0pt}\ {\isacharparenleft}{\kern0pt}\isaconst{gml{\isacharunderscore}{\kern0pt}instT}\ \isavar{a}\ \isavar{B}{\isacharparenright}{\kern0pt}}%
}%
\SNIP{Hybrids-Paper-Statements:context:gset+1-0}{%
\isakeywordONE{context}\isamarkupfalse%
\ gset%
}%
\SNIP{Hybrids-Paper-Statements:thm:gs-allE-beta+3-0}{%
\isakeywordONE{thm}\isamarkupfalse%
\ gs{\isacharunderscore}{\kern0pt}allE{\isacharunderscore}{\kern0pt}beta%
\isanewline%
}%
\SNIP{Hybrids-Paper-Statements:thm:gs-allE-beta+3-1}{%
\isa{{\isasymlbrakk}\isaconst{gset}\ \isavar{sS}\ \isavar{sEq}\ \isavar{sMem}\ \isavar{sAll}\ \isavar{ent}{\isacharsemicolon}{\kern0pt}\ \isavar{ent}\ \isavar{{\isasymGamma}}\ {\isacharparenleft}{\kern0pt}\isavar{sAll}\ {\isacharparenleft}{\kern0pt}\isactrlbold {\isasymlambda}\isavar{b}{\isacharparenright}{\kern0pt}{\isacharparenright}{\kern0pt}{\isacharsemicolon}{\kern0pt}\ \isavar{ent}\ \isavar{{\isasymGamma}}\ {\isacharparenleft}{\kern0pt}\isavar{sS}\ \isavar{x}{\isacharparenright}{\kern0pt}{\isasymrbrakk}\ {\isasymLongrightarrow}\ \isavar{ent}\ \isavar{{\isasymGamma}}\ {\isacharparenleft}{\kern0pt}\isaconst{bsub}\ \isavar{x}\ \isavar{b}{\isacharparenright}{\kern0pt}}%
}%
\SNIP{Hybrids-Paper-Statements:thm:gs-allI-fr+3-0}{%
\isakeywordONE{thm}\isamarkupfalse%
\ gs{\isacharunderscore}{\kern0pt}allI{\isacharunderscore}{\kern0pt}fr%
\isanewline%
}%
\SNIP{Hybrids-Paper-Statements:thm:gs-allI-fr+3-1}{%
\isa{{\isasymlbrakk}\isaconst{gset}\ \isavar{sS}\ \isavar{sEq}\ \isavar{sMem}\ \isavar{sAll}\ \isavar{ent}{\isacharsemicolon}{\kern0pt}\ \isaconst{wfc}\ \isavar{{\isasymGamma}}{\isacharsemicolon}{\kern0pt}\ {\isasymnot}\ \isaconst{free}\ \isavar{i}\ \isavar{{\isasymGamma}}{\isacharsemicolon}{\kern0pt}\ {\isasymnot}\ \isaconst{free}\ \isavar{i}\ {\isacharparenleft}{\kern0pt}\isactrlbold {\isasymlambda}\isavar{b}{\isacharparenright}{\kern0pt}{\isacharsemicolon}{\kern0pt}\ \isavar{ent}\ {\isacharparenleft}{\kern0pt}\isavar{sS}\ {\isacharparenleft}{\kern0pt}\isaconst{trmVar}\ \isavar{i}{\isacharparenright}{\kern0pt}\ {\isasymtriangleright}\ \isavar{{\isasymGamma}}{\isacharparenright}{\kern0pt}\ {\isacharparenleft}{\kern0pt}\isaconst{bsub}\ {\isacharparenleft}{\kern0pt}\isaconst{trmVar}\ \isavar{i}{\isacharparenright}{\kern0pt}\ \isavar{b}{\isacharparenright}{\kern0pt}{\isasymrbrakk}\ {\isasymLongrightarrow}\ \isavar{ent}\ \isavar{{\isasymGamma}}\ {\isacharparenleft}{\kern0pt}\isavar{sAll}\ {\isacharparenleft}{\kern0pt}\isactrlbold {\isasymlambda}\isavar{b}{\isacharparenright}{\kern0pt}{\isacharparenright}{\kern0pt}}%
}%
\SNIP{Hybrids-Paper-Statements:thm:gs-allI-open+3-0}{%
\isakeywordONE{thm}\isamarkupfalse%
\ gs{\isacharunderscore}{\kern0pt}allI{\isacharunderscore}{\kern0pt}open%
\isanewline%
}%
\SNIP{Hybrids-Paper-Statements:thm:gs-allI-open+3-1}{%
\isa{{\isasymlbrakk}\isaconst{gset}\ \isavar{sS}\ \isavar{sEq}\ \isavar{sMem}\ \isavar{sAll}\ \isavar{ent}{\isacharsemicolon}{\kern0pt}\ \isavar{ent}\ {\isacharparenleft}{\kern0pt}\isavar{sS}\ \isactrlbold v\isactrlsub {\isadigit{0}}\ {\isasymtriangleright}\ {\isasymupharpoonleft}\isavar{{\isasymGamma}}{\isacharparenright}{\kern0pt}\ \isavar{c}{\isasymrbrakk}\ {\isasymLongrightarrow}\ \isavar{ent}\ \isavar{{\isasymGamma}}\ {\isacharparenleft}{\kern0pt}\isavar{sAll}\ {\isacharparenleft}{\kern0pt}\isactrlbold {\isasymlambda}\isavar{c}{\isacharparenright}{\kern0pt}{\isacharparenright}{\kern0pt}}%
}%
\SNIP{Hybrids-Paper-Statements:thm:gs-andI+3-0}{%
\isakeywordONE{thm}\isamarkupfalse%
\ gs{\isacharunderscore}{\kern0pt}andI%
\isanewline%
}%
\SNIP{Hybrids-Paper-Statements:thm:gs-andI+3-1}{%
\isa{{\isasymlbrakk}\isaconst{gset}\ \isavar{sS}\ \isavar{sEq}\ \isavar{sMem}\ \isavar{sAll}\ \isavar{ent}{\isacharsemicolon}{\kern0pt}\ \isavar{ent}\ \isavar{{\isasymGamma}}\ \isavar{a}{\isacharsemicolon}{\kern0pt}\ \isavar{ent}\ \isavar{{\isasymGamma}}\ \isavar{b}{\isasymrbrakk}\ {\isasymLongrightarrow}\ \isavar{ent}\ \isavar{{\isasymGamma}}\ {\isacharparenleft}{\kern0pt}\isavar{a}\ \isactrlbold {\isasymand}\ \isavar{b}{\isacharparenright}{\kern0pt}}%
}%
\SNIP{Hybrids-Paper-Statements:thm:gs-and-TB+3-0}{%
\isakeywordONE{thm}\isamarkupfalse%
\ gs{\isacharunderscore}{\kern0pt}and{\isacharunderscore}{\kern0pt}TB%
\isanewline%
}%
\SNIP{Hybrids-Paper-Statements:thm:gs-and-TB+3-1}{%
\isa{{\isasymlbrakk}\isaconst{gset}\ \isavar{sS}\ \isavar{sEq}\ \isavar{sMem}\ \isavar{sAll}\ \isavar{ent}{\isacharsemicolon}{\kern0pt}\ \isavar{ent}\ \isavar{{\isasymGamma}}\ {\isacharparenleft}{\kern0pt}\isavar{p}\ \isactrlbold B{\isacharparenright}{\kern0pt}{\isacharsemicolon}{\kern0pt}\ \isavar{ent}\ {\isacharparenleft}{\kern0pt}\isavar{p}\ {\isasymtriangleright}\ \isavar{{\isasymGamma}}{\isacharparenright}{\kern0pt}\ {\isacharparenleft}{\kern0pt}\isavar{q}\ \isactrlbold B{\isacharparenright}{\kern0pt}{\isasymrbrakk}\ {\isasymLongrightarrow}\ \isavar{ent}\ \isavar{{\isasymGamma}}\ {\isacharparenleft}{\kern0pt}\isavar{p}\ \isactrlbold {\isasymand}\ \isavar{q}\ \isactrlbold B{\isacharparenright}{\kern0pt}}%
}%
\SNIP{Hybrids-Paper-Statements:thm:gs-ballI+3-0}{%
\isakeywordONE{thm}\isamarkupfalse%
\ gs{\isacharunderscore}{\kern0pt}ballI%
\isanewline%
}%
\SNIP{Hybrids-Paper-Statements:thm:gs-ballI+3-1}{%
\isa{{\isasymlbrakk}\isaconst{gset}\ \isavar{sS}\ \isavar{sEq}\ \isavar{sMem}\ \isavar{sAll}\ \isavar{ent}{\isacharsemicolon}{\kern0pt}\ \isaconst{wfc}\ \isavar{{\isasymGamma}}{\isacharsemicolon}{\kern0pt}\ \isavar{ent}\ \isavar{{\isasymGamma}}\ {\isacharparenleft}{\kern0pt}\isavar{sS}\ \isavar{a}{\isacharparenright}{\kern0pt}{\isacharsemicolon}{\kern0pt}\ \isaconst{wft}\ \isavar{g}{\isacharsemicolon}{\kern0pt}\ {\isasymAnd}\isabound{{\isasymDelta}}\ \isabound{x}{\isachardot}{\kern0pt}\ {\isasymlbrakk}\isaconst{wfc}\ \isabound{{\isasymDelta}}{\isacharsemicolon}{\kern0pt}\ {\isasymAnd}\isabound{{\isasymphi}}{\isachardot}{\kern0pt}\ \isavar{ent}\ \isavar{{\isasymGamma}}\ \isabound{{\isasymphi}}\ {\isasymLongrightarrow}\ \isavar{ent}\ \isabound{{\isasymDelta}}\ \isabound{{\isasymphi}}{\isacharsemicolon}{\kern0pt}\ \isavar{ent}\ \isabound{{\isasymDelta}}\ {\isacharparenleft}{\kern0pt}\isavar{sS}\ \isabound{x}{\isacharparenright}{\kern0pt}{\isacharsemicolon}{\kern0pt}\ \isavar{ent}\ \isabound{{\isasymDelta}}\ {\isacharparenleft}{\kern0pt}\isavar{sMem}\ \isabound{x}\ \isavar{a}{\isacharparenright}{\kern0pt}{\isasymrbrakk}\ {\isasymLongrightarrow}\ \isavar{ent}\ \isabound{{\isasymDelta}}\ {\isacharparenleft}{\kern0pt}\isavar{g}\ \isactrlbold {\isasymcdot}\ \isabound{x}{\isacharparenright}{\kern0pt}{\isasymrbrakk}\ {\isasymLongrightarrow}\ \isavar{ent}\ \isavar{{\isasymGamma}}\ {\isacharparenleft}{\kern0pt}\isaconst{gset{\isacharunderscore}{\kern0pt}ops{\isachardot}{\kern0pt}sBall}\ \isavar{sMem}\ \isavar{sAll}\ \isavar{a}\ \isavar{g}{\isacharparenright}{\kern0pt}}%
}%
\SNIP{Hybrids-Paper-Statements:thm:gs-contrapos+3-0}{%
\isakeywordONE{thm}\isamarkupfalse%
\ gs{\isacharunderscore}{\kern0pt}contrapos%
\isanewline%
}%
\SNIP{Hybrids-Paper-Statements:thm:gs-contrapos+3-1}{%
\isa{{\isasymlbrakk}\isaconst{gset}\ \isavar{sS}\ \isavar{sEq}\ \isavar{sMem}\ \isavar{sAll}\ \isavar{ent}{\isacharsemicolon}{\kern0pt}\ \isavar{ent}\ \isavar{{\isasymGamma}}\ {\isacharparenleft}{\kern0pt}\isavar{p}\ \isactrlbold B{\isacharparenright}{\kern0pt}{\isacharsemicolon}{\kern0pt}\ \isavar{ent}\ {\isacharparenleft}{\kern0pt}\isavar{p}\ {\isasymtriangleright}\ \isavar{{\isasymGamma}}{\isacharparenright}{\kern0pt}\ \isavar{q}{\isacharsemicolon}{\kern0pt}\ \isavar{ent}\ \isavar{{\isasymGamma}}\ {\isacharparenleft}{\kern0pt}\isactrlbold {\isasymnot}\isavar{q}{\isacharparenright}{\kern0pt}{\isasymrbrakk}\ {\isasymLongrightarrow}\ \isavar{ent}\ \isavar{{\isasymGamma}}\ {\isacharparenleft}{\kern0pt}\isactrlbold {\isasymnot}\isavar{p}{\isacharparenright}{\kern0pt}}%
}%
\SNIP{Hybrids-Paper-Statements:thm:gs-conv-TB+3-0}{%
\isakeywordONE{thm}\isamarkupfalse%
\ gs{\isacharunderscore}{\kern0pt}conv{\isacharunderscore}{\kern0pt}TB%
\isanewline%
}%
\SNIP{Hybrids-Paper-Statements:thm:gs-conv-TB+3-1}{%
\isa{{\isasymlbrakk}\isaconst{gset}\ \isavar{sS}\ \isavar{sEq}\ \isavar{sMem}\ \isavar{sAll}\ \isavar{ent}{\isacharsemicolon}{\kern0pt}\ \isavar{ent}\ \isavar{{\isasymGamma}}\ {\isacharparenleft}{\kern0pt}\isavar{q}\ \isactrlbold B{\isacharparenright}{\kern0pt}{\isacharsemicolon}{\kern0pt}\ \isaconst{hstep}\ \isavar{p}\ \isavar{q}{\isacharsemicolon}{\kern0pt}\ \isaconst{wft}\ \isavar{p}{\isasymrbrakk}\ {\isasymLongrightarrow}\ \isavar{ent}\ \isavar{{\isasymGamma}}\ {\isacharparenleft}{\kern0pt}\isavar{p}\ \isactrlbold B{\isacharparenright}{\kern0pt}}%
}%
\SNIP{Hybrids-Paper-Statements:thm:gs-eqD1+3-0}{%
\isakeywordONE{thm}\isamarkupfalse%
\ gs{\isacharunderscore}{\kern0pt}eqD{\isadigit{1}}%
\isanewline%
}%
\SNIP{Hybrids-Paper-Statements:thm:gs-eqD1+3-1}{%
\isa{{\isasymlbrakk}\isaconst{gset}\ \isavar{sS}\ \isavar{sEq}\ \isavar{sMem}\ \isavar{sAll}\ \isavar{ent}{\isacharsemicolon}{\kern0pt}\ \isavar{ent}\ \isavar{{\isasymGamma}}\ {\isacharparenleft}{\kern0pt}\isavar{sEq}\ \isavar{a}\ \isavar{b}{\isacharparenright}{\kern0pt}{\isasymrbrakk}\ {\isasymLongrightarrow}\ \isavar{ent}\ \isavar{{\isasymGamma}}\ {\isacharparenleft}{\kern0pt}\isavar{sS}\ \isavar{a}{\isacharparenright}{\kern0pt}}%
}%
\SNIP{Hybrids-Paper-Statements:thm:gs-eqTI+3-0}{%
\isakeywordONE{thm}\isamarkupfalse%
\ gs{\isacharunderscore}{\kern0pt}eqTI%
\isanewline%
}%
\SNIP{Hybrids-Paper-Statements:thm:gs-eqTI+3-1}{%
\isa{{\isasymlbrakk}\isaconst{gset}\ \isavar{sS}\ \isavar{sEq}\ \isavar{sMem}\ \isavar{sAll}\ \isavar{ent}{\isacharsemicolon}{\kern0pt}\ \isavar{ent}\ \isavar{{\isasymGamma}}\ {\isacharparenleft}{\kern0pt}\isavar{sS}\ \isavar{a}{\isacharparenright}{\kern0pt}{\isacharsemicolon}{\kern0pt}\ \isavar{ent}\ \isavar{{\isasymGamma}}\ {\isacharparenleft}{\kern0pt}\isavar{sS}\ \isavar{b}{\isacharparenright}{\kern0pt}{\isasymrbrakk}\ {\isasymLongrightarrow}\ \isavar{ent}\ \isavar{{\isasymGamma}}\ {\isacharparenleft}{\kern0pt}\isavar{sEq}\ \isavar{a}\ \isavar{b}\ \isactrlbold B{\isacharparenright}{\kern0pt}}%
}%
\SNIP{Hybrids-Paper-Statements:thm:gs-eq-refl+3-0}{%
\isakeywordONE{thm}\isamarkupfalse%
\ gs{\isacharunderscore}{\kern0pt}eq{\isacharunderscore}{\kern0pt}refl%
\isanewline%
}%
\SNIP{Hybrids-Paper-Statements:thm:gs-eq-refl+3-1}{%
\isa{{\isasymlbrakk}\isaconst{gset}\ \isavar{sS}\ \isavar{sEq}\ \isavar{sMem}\ \isavar{sAll}\ \isavar{ent}{\isacharsemicolon}{\kern0pt}\ \isavar{ent}\ \isavar{{\isasymGamma}}\ {\isacharparenleft}{\kern0pt}\isavar{sS}\ \isavar{a}{\isacharparenright}{\kern0pt}{\isasymrbrakk}\ {\isasymLongrightarrow}\ \isavar{ent}\ \isavar{{\isasymGamma}}\ {\isacharparenleft}{\kern0pt}\isavar{sEq}\ \isavar{a}\ \isavar{a}{\isacharparenright}{\kern0pt}}%
}%
\SNIP{Hybrids-Paper-Statements:thm:gs-eq-subs+3-0}{%
\isakeywordONE{thm}\isamarkupfalse%
\ gs{\isacharunderscore}{\kern0pt}eq{\isacharunderscore}{\kern0pt}subs%
\isanewline%
}%
\SNIP{Hybrids-Paper-Statements:thm:gs-eq-subs+3-1}{%
\isa{{\isasymlbrakk}\isaconst{gset}\ \isavar{sS}\ \isavar{sEq}\ \isavar{sMem}\ \isavar{sAll}\ \isavar{ent}{\isacharsemicolon}{\kern0pt}\ \isavar{ent}\ \isavar{{\isasymGamma}}\ {\isacharparenleft}{\kern0pt}\isavar{sEq}\ \isavar{a}\ \isavar{b}{\isacharparenright}{\kern0pt}{\isacharsemicolon}{\kern0pt}\ \isavar{ent}\ \isavar{{\isasymGamma}}\ {\isacharparenleft}{\kern0pt}{\isacharbrackleft}{\kern0pt}\isavar{i}{\isasymZpinj}\isavar{a}{\isacharbrackright}{\kern0pt}\isavar{p}{\isacharparenright}{\kern0pt}{\isacharsemicolon}{\kern0pt}\ \isaconst{wft}\ \isavar{p}{\isasymrbrakk}\ {\isasymLongrightarrow}\ \isavar{ent}\ \isavar{{\isasymGamma}}\ {\isacharparenleft}{\kern0pt}{\isacharbrackleft}{\kern0pt}\isavar{i}{\isasymZpinj}\isavar{b}{\isacharbrackright}{\kern0pt}\isavar{p}{\isacharparenright}{\kern0pt}}%
}%
\SNIP{Hybrids-Paper-Statements:thm:gs-eq-sym+3-0}{%
\isakeywordONE{thm}\isamarkupfalse%
\ gs{\isacharunderscore}{\kern0pt}eq{\isacharunderscore}{\kern0pt}sym%
\isanewline%
}%
\SNIP{Hybrids-Paper-Statements:thm:gs-eq-sym+3-1}{%
\isa{{\isasymlbrakk}\isaconst{gset}\ \isavar{sS}\ \isavar{sEq}\ \isavar{sMem}\ \isavar{sAll}\ \isavar{ent}{\isacharsemicolon}{\kern0pt}\ \isavar{ent}\ \isavar{{\isasymGamma}}\ {\isacharparenleft}{\kern0pt}\isavar{sEq}\ \isavar{a}\ \isavar{b}{\isacharparenright}{\kern0pt}{\isasymrbrakk}\ {\isasymLongrightarrow}\ \isavar{ent}\ \isavar{{\isasymGamma}}\ {\isacharparenleft}{\kern0pt}\isavar{sEq}\ \isavar{b}\ \isavar{a}{\isacharparenright}{\kern0pt}}%
}%
\SNIP{Hybrids-Paper-Statements:thm:gs-eq-trans+3-0}{%
\isakeywordONE{thm}\isamarkupfalse%
\ gs{\isacharunderscore}{\kern0pt}eq{\isacharunderscore}{\kern0pt}trans%
\isanewline%
}%
\SNIP{Hybrids-Paper-Statements:thm:gs-eq-trans+3-1}{%
\isa{{\isasymlbrakk}\isaconst{gset}\ \isavar{sS}\ \isavar{sEq}\ \isavar{sMem}\ \isavar{sAll}\ \isavar{ent}{\isacharsemicolon}{\kern0pt}\ \isavar{ent}\ \isavar{{\isasymGamma}}\ {\isacharparenleft}{\kern0pt}\isavar{sEq}\ \isavar{a}\ \isavar{b}{\isacharparenright}{\kern0pt}{\isacharsemicolon}{\kern0pt}\ \isavar{ent}\ \isavar{{\isasymGamma}}\ {\isacharparenleft}{\kern0pt}\isavar{sEq}\ \isavar{b}\ \isavar{c}{\isacharparenright}{\kern0pt}{\isasymrbrakk}\ {\isasymLongrightarrow}\ \isavar{ent}\ \isavar{{\isasymGamma}}\ {\isacharparenleft}{\kern0pt}\isavar{sEq}\ \isavar{a}\ \isavar{c}{\isacharparenright}{\kern0pt}}%
}%
\SNIP{Hybrids-Paper-Statements:thm:gs-iffI+3-0}{%
\isakeywordONE{thm}\isamarkupfalse%
\ gs{\isacharunderscore}{\kern0pt}iffI%
\isanewline%
}%
\SNIP{Hybrids-Paper-Statements:thm:gs-iffI+3-1}{%
\isa{{\isasymlbrakk}\isaconst{gset}\ \isavar{sS}\ \isavar{sEq}\ \isavar{sMem}\ \isavar{sAll}\ \isavar{ent}{\isacharsemicolon}{\kern0pt}\ \isavar{ent}\ \isavar{{\isasymGamma}}\ {\isacharparenleft}{\kern0pt}\isavar{p}\ \isactrlbold B{\isacharparenright}{\kern0pt}{\isacharsemicolon}{\kern0pt}\ \isavar{ent}\ \isavar{{\isasymGamma}}\ {\isacharparenleft}{\kern0pt}\isavar{q}\ \isactrlbold B{\isacharparenright}{\kern0pt}{\isacharsemicolon}{\kern0pt}\ \isavar{ent}\ {\isacharparenleft}{\kern0pt}\isavar{p}\ {\isasymtriangleright}\ \isavar{{\isasymGamma}}{\isacharparenright}{\kern0pt}\ \isavar{q}{\isacharsemicolon}{\kern0pt}\ \isavar{ent}\ {\isacharparenleft}{\kern0pt}\isavar{q}\ {\isasymtriangleright}\ \isavar{{\isasymGamma}}{\isacharparenright}{\kern0pt}\ \isavar{p}{\isasymrbrakk}\ {\isasymLongrightarrow}\ \isavar{ent}\ \isavar{{\isasymGamma}}\ {\isacharparenleft}{\kern0pt}\isavar{p}\ \isactrlbold {\isasymlongleftrightarrow}\ \isavar{q}{\isacharparenright}{\kern0pt}}%
}%
\SNIP{Hybrids-Paper-Statements:thm:gs-memS+3-0}{%
\isakeywordONE{thm}\isamarkupfalse%
\ gs{\isacharunderscore}{\kern0pt}memS%
\isanewline%
}%
\SNIP{Hybrids-Paper-Statements:thm:gs-memS+3-1}{%
\isa{{\isasymlbrakk}\isaconst{gset}\ \isavar{sS}\ \isavar{sEq}\ \isavar{sMem}\ \isavar{sAll}\ \isavar{ent}{\isacharsemicolon}{\kern0pt}\ \isavar{ent}\ \isavar{{\isasymGamma}}\ {\isacharparenleft}{\kern0pt}\isavar{sMem}\ \isavar{x}\ \isavar{a}{\isacharparenright}{\kern0pt}{\isacharsemicolon}{\kern0pt}\ \isavar{ent}\ \isavar{{\isasymGamma}}\ {\isacharparenleft}{\kern0pt}\isavar{sS}\ \isavar{a}{\isacharparenright}{\kern0pt}{\isasymrbrakk}\ {\isasymLongrightarrow}\ \isavar{ent}\ \isavar{{\isasymGamma}}\ {\isacharparenleft}{\kern0pt}\isavar{sS}\ \isavar{x}{\isacharparenright}{\kern0pt}}%
}%
\SNIP{Hybrids-Paper-Statements:thm:gs-memTI+3-0}{%
\isakeywordONE{thm}\isamarkupfalse%
\ gs{\isacharunderscore}{\kern0pt}memTI%
\isanewline%
}%
\SNIP{Hybrids-Paper-Statements:thm:gs-memTI+3-1}{%
\isa{{\isasymlbrakk}\isaconst{gset}\ \isavar{sS}\ \isavar{sEq}\ \isavar{sMem}\ \isavar{sAll}\ \isavar{ent}{\isacharsemicolon}{\kern0pt}\ \isavar{ent}\ \isavar{{\isasymGamma}}\ {\isacharparenleft}{\kern0pt}\isavar{sS}\ \isavar{x}{\isacharparenright}{\kern0pt}{\isacharsemicolon}{\kern0pt}\ \isavar{ent}\ \isavar{{\isasymGamma}}\ {\isacharparenleft}{\kern0pt}\isavar{sS}\ \isavar{a}{\isacharparenright}{\kern0pt}{\isasymrbrakk}\ {\isasymLongrightarrow}\ \isavar{ent}\ \isavar{{\isasymGamma}}\ {\isacharparenleft}{\kern0pt}\isavar{sMem}\ \isavar{x}\ \isavar{a}\ \isactrlbold B{\isacharparenright}{\kern0pt}}%
}%
\SNIP{Hybrids-Paper-Statements:thm:gs-mem-eqL+3-0}{%
\isakeywordONE{thm}\isamarkupfalse%
\ gs{\isacharunderscore}{\kern0pt}mem{\isacharunderscore}{\kern0pt}eqL%
\isanewline%
}%
\SNIP{Hybrids-Paper-Statements:thm:gs-mem-eqL+3-1}{%
\isa{{\isasymlbrakk}\isaconst{gset}\ \isavar{sS}\ \isavar{sEq}\ \isavar{sMem}\ \isavar{sAll}\ \isavar{ent}{\isacharsemicolon}{\kern0pt}\ \isavar{ent}\ \isavar{{\isasymGamma}}\ {\isacharparenleft}{\kern0pt}\isavar{sEq}\ \isavar{x}\ \isavar{y}{\isacharparenright}{\kern0pt}{\isacharsemicolon}{\kern0pt}\ \isavar{ent}\ \isavar{{\isasymGamma}}\ {\isacharparenleft}{\kern0pt}\isavar{sMem}\ \isavar{x}\ \isavar{a}{\isacharparenright}{\kern0pt}{\isasymrbrakk}\ {\isasymLongrightarrow}\ \isavar{ent}\ \isavar{{\isasymGamma}}\ {\isacharparenleft}{\kern0pt}\isavar{sMem}\ \isavar{y}\ \isavar{a}{\isacharparenright}{\kern0pt}}%
}%
\SNIP{Hybrids-Paper-Statements:thm:gs-mem-eqR+3-0}{%
\isakeywordONE{thm}\isamarkupfalse%
\ gs{\isacharunderscore}{\kern0pt}mem{\isacharunderscore}{\kern0pt}eqR%
\isanewline%
}%
\SNIP{Hybrids-Paper-Statements:thm:gs-mem-eqR+3-1}{%
\isa{{\isasymlbrakk}\isaconst{gset}\ \isavar{sS}\ \isavar{sEq}\ \isavar{sMem}\ \isavar{sAll}\ \isavar{ent}{\isacharsemicolon}{\kern0pt}\ \isavar{ent}\ \isavar{{\isasymGamma}}\ {\isacharparenleft}{\kern0pt}\isavar{sEq}\ \isavar{a}\ \isavar{b}{\isacharparenright}{\kern0pt}{\isacharsemicolon}{\kern0pt}\ \isavar{ent}\ \isavar{{\isasymGamma}}\ {\isacharparenleft}{\kern0pt}\isavar{sMem}\ \isavar{x}\ \isavar{a}{\isacharparenright}{\kern0pt}{\isasymrbrakk}\ {\isasymLongrightarrow}\ \isavar{ent}\ \isavar{{\isasymGamma}}\ {\isacharparenleft}{\kern0pt}\isavar{sMem}\ \isavar{x}\ \isavar{b}{\isacharparenright}{\kern0pt}}%
}%
\SNIP{Hybrids-Paper-Statements:thm:gs-mem-hyp+3-0}{%
\isakeywordONE{thm}\isamarkupfalse%
\ gs{\isacharunderscore}{\kern0pt}mem{\isacharunderscore}{\kern0pt}hyp%
\isanewline%
}%
\SNIP{Hybrids-Paper-Statements:thm:gs-mem-hyp+3-1}{%
\isa{{\isasymlbrakk}\isaconst{gset}\ \isavar{sS}\ \isavar{sEq}\ \isavar{sMem}\ \isavar{sAll}\ \isavar{ent}{\isacharsemicolon}{\kern0pt}\ \isavar{c}\ {\isacharbar}{\kern0pt}{\isasymin}{\isacharbar}{\kern0pt}\ \isavar{{\isasymGamma}}{\isacharsemicolon}{\kern0pt}\ \isaconst{wft}\ \isavar{c}{\isasymrbrakk}\ {\isasymLongrightarrow}\ \isavar{ent}\ \isavar{{\isasymGamma}}\ \isavar{c}}%
}%
\SNIP{Hybrids-Paper-Statements:thm:gs-not-allE+3-0}{%
\isakeywordONE{thm}\isamarkupfalse%
\ gs{\isacharunderscore}{\kern0pt}not{\isacharunderscore}{\kern0pt}allE%
\isanewline%
}%
\SNIP{Hybrids-Paper-Statements:thm:gs-not-allE+3-1}{%
\isa{{\isasymlbrakk}\isaconst{gset}\ \isavar{sS}\ \isavar{sEq}\ \isavar{sMem}\ \isavar{sAll}\ \isavar{ent}{\isacharsemicolon}{\kern0pt}\ \isavar{ent}\ \isavar{{\isasymGamma}}\ {\isacharparenleft}{\kern0pt}\isactrlbold {\isasymnot}\isavar{sAll}\ \isavar{f}{\isacharparenright}{\kern0pt}{\isacharsemicolon}{\kern0pt}\ \isavar{ent}\ {\isacharparenleft}{\kern0pt}\isavar{sS}\ \isactrlbold v\isactrlsub {\isadigit{0}}\ {\isasymtriangleright}\ \isactrlbold {\isasymnot}{\isacharparenleft}{\kern0pt}{\isasymupharpoonleft}\isavar{f}{\isacharparenright}{\kern0pt}\ \isactrlbold {\isasymcdot}\ \isactrlbold v\isactrlsub {\isadigit{0}}\ {\isasymtriangleright}\ {\isasymupharpoonleft}\isavar{{\isasymGamma}}{\isacharparenright}{\kern0pt}\ {\isacharparenleft}{\kern0pt}{\isasymupharpoonleft}\isavar{c}{\isacharparenright}{\kern0pt}{\isasymrbrakk}\ {\isasymLongrightarrow}\ \isavar{ent}\ \isavar{{\isasymGamma}}\ \isavar{c}}%
}%
\SNIP{Hybrids-Paper-Statements:thm:gs-subD+3-0}{%
\isakeywordONE{thm}\isamarkupfalse%
\ gs{\isacharunderscore}{\kern0pt}subD%
\isanewline%
}%
\SNIP{Hybrids-Paper-Statements:thm:gs-subD+3-1}{%
\isa{{\isasymlbrakk}\isaconst{gset}\ \isavar{sS}\ \isavar{sEq}\ \isavar{sMem}\ \isavar{sAll}\ \isavar{ent}{\isacharsemicolon}{\kern0pt}\ \isavar{ent}\ \isavar{{\isasymGamma}}\ {\isacharparenleft}{\kern0pt}\isaconst{gset{\isacharunderscore}{\kern0pt}ops{\isachardot}{\kern0pt}sSub}\ \isavar{sMem}\ \isavar{sAll}\ \isavar{a}\ \isavar{b}{\isacharparenright}{\kern0pt}{\isacharsemicolon}{\kern0pt}\ \isavar{ent}\ \isavar{{\isasymGamma}}\ {\isacharparenleft}{\kern0pt}\isavar{sS}\ \isavar{x}{\isacharparenright}{\kern0pt}{\isacharsemicolon}{\kern0pt}\ \isavar{ent}\ \isavar{{\isasymGamma}}\ {\isacharparenleft}{\kern0pt}\isavar{sMem}\ \isavar{x}\ \isavar{a}{\isacharparenright}{\kern0pt}{\isasymrbrakk}\ {\isasymLongrightarrow}\ \isavar{ent}\ \isavar{{\isasymGamma}}\ {\isacharparenleft}{\kern0pt}\isavar{sMem}\ \isavar{x}\ \isavar{b}{\isacharparenright}{\kern0pt}}%
}%
\SNIP{Hybrids-Paper-Statements:thm:gs-subI+3-0}{%
\isakeywordONE{thm}\isamarkupfalse%
\ gs{\isacharunderscore}{\kern0pt}subI%
\isanewline%
}%
\SNIP{Hybrids-Paper-Statements:thm:gs-subI+3-1}{%
\isa{{\isasymlbrakk}\isaconst{gset}\ \isavar{sS}\ \isavar{sEq}\ \isavar{sMem}\ \isavar{sAll}\ \isavar{ent}{\isacharsemicolon}{\kern0pt}\ \isaconst{wfc}\ \isavar{{\isasymGamma}}{\isacharsemicolon}{\kern0pt}\ \isavar{ent}\ \isavar{{\isasymGamma}}\ {\isacharparenleft}{\kern0pt}\isavar{sS}\ \isavar{a}{\isacharparenright}{\kern0pt}{\isacharsemicolon}{\kern0pt}\ \isaconst{wft}\ \isavar{b}{\isacharsemicolon}{\kern0pt}\ {\isasymAnd}\isabound{{\isasymDelta}}\ \isabound{x}{\isachardot}{\kern0pt}\ {\isasymlbrakk}\isaconst{wfc}\ \isabound{{\isasymDelta}}{\isacharsemicolon}{\kern0pt}\ {\isasymAnd}\isabound{{\isasymphi}}{\isachardot}{\kern0pt}\ \isavar{ent}\ \isavar{{\isasymGamma}}\ \isabound{{\isasymphi}}\ {\isasymLongrightarrow}\ \isavar{ent}\ \isabound{{\isasymDelta}}\ \isabound{{\isasymphi}}{\isacharsemicolon}{\kern0pt}\ \isavar{ent}\ \isabound{{\isasymDelta}}\ {\isacharparenleft}{\kern0pt}\isavar{sS}\ \isabound{x}{\isacharparenright}{\kern0pt}{\isacharsemicolon}{\kern0pt}\ \isavar{ent}\ \isabound{{\isasymDelta}}\ {\isacharparenleft}{\kern0pt}\isavar{sMem}\ \isabound{x}\ \isavar{a}{\isacharparenright}{\kern0pt}{\isasymrbrakk}\ {\isasymLongrightarrow}\ \isavar{ent}\ \isabound{{\isasymDelta}}\ {\isacharparenleft}{\kern0pt}\isavar{sMem}\ \isabound{x}\ \isavar{b}{\isacharparenright}{\kern0pt}{\isasymrbrakk}\ {\isasymLongrightarrow}\ \isavar{ent}\ \isavar{{\isasymGamma}}\ {\isacharparenleft}{\kern0pt}\isaconst{gset{\isacharunderscore}{\kern0pt}ops{\isachardot}{\kern0pt}sSub}\ \isavar{sMem}\ \isavar{sAll}\ \isavar{a}\ \isavar{b}{\isacharparenright}{\kern0pt}}%
}%
\SNIP{Hybrids-Paper-Statements:thm:gs-wpI-all+3-0}{%
\isakeywordONE{thm}\isamarkupfalse%
\ gs{\isacharunderscore}{\kern0pt}wpI{\isacharunderscore}{\kern0pt}all%
\isanewline%
}%
\SNIP{Hybrids-Paper-Statements:thm:gs-wpI-all+3-1}{%
\isa{{\isasymlbrakk}\isaconst{gset}\ \isavar{sS}\ \isavar{sEq}\ \isavar{sMem}\ \isavar{sAll}\ \isavar{ent}{\isacharsemicolon}{\kern0pt}\ \isaconst{wfc}\ \isavar{{\isasymGamma}}{\isacharsemicolon}{\kern0pt}\ {\isasymAnd}\isabound{{\isasymDelta}}\ \isabound{x}{\isachardot}{\kern0pt}\ {\isasymlbrakk}\isaconst{wfc}\ \isabound{{\isasymDelta}}{\isacharsemicolon}{\kern0pt}\ {\isasymAnd}\isabound{{\isasymphi}}{\isachardot}{\kern0pt}\ \isavar{ent}\ \isavar{{\isasymGamma}}\ \isabound{{\isasymphi}}\ {\isasymLongrightarrow}\ \isavar{ent}\ \isabound{{\isasymDelta}}\ \isabound{{\isasymphi}}{\isacharsemicolon}{\kern0pt}\ \isavar{ent}\ \isabound{{\isasymDelta}}\ {\isacharparenleft}{\kern0pt}\isavar{sS}\ \isabound{x}{\isacharparenright}{\kern0pt}{\isasymrbrakk}\ {\isasymLongrightarrow}\ \isavar{ent}\ \isabound{{\isasymDelta}}\ {\isacharparenleft}{\kern0pt}\isaconst{bsub}\ \isabound{x}\ \isavar{b}{\isacharparenright}{\kern0pt}{\isasymrbrakk}\ {\isasymLongrightarrow}\ \isavar{ent}\ \isavar{{\isasymGamma}}\ {\isacharparenleft}{\kern0pt}\isavar{sAll}\ {\isacharparenleft}{\kern0pt}\isactrlbold {\isasymlambda}\isavar{b}{\isacharparenright}{\kern0pt}{\isacharparenright}{\kern0pt}}%
}%
\SNIP{Hybrids-Paper-Statements:thm:gz-allE-ms+3-0}{%
\isakeywordONE{thm}\isamarkupfalse%
\ gz{\isacharunderscore}{\kern0pt}allE{\isacharunderscore}{\kern0pt}ms%
\isanewline%
}%
\SNIP{Hybrids-Paper-Statements:thm:gz-allE-ms+3-1}{%
\isa{{\isasymlbrakk}\isaconst{gset}\ \isavar{sS}\ \isavar{sEq}\ \isavar{sMem}\ \isavar{sAll}\ \isavar{ent}{\isacharsemicolon}{\kern0pt}\ \isavar{ent}\ \isavar{{\isasymDelta}}\ {\isacharparenleft}{\kern0pt}\isaconst{gzms}\ \isavar{ts}\ {\isasymdownharpoonleft}\ \isavar{sAll}\ {\isacharparenleft}{\kern0pt}\isactrlbold {\isasymlambda}\isavar{b}{\isacharparenright}{\kern0pt}{\isacharparenright}{\kern0pt}{\isacharsemicolon}{\kern0pt}\ \isavar{ent}\ \isavar{{\isasymDelta}}\ {\isacharparenleft}{\kern0pt}\isavar{sS}\ \isavar{x}{\isacharparenright}{\kern0pt}{\isasymrbrakk}\ {\isasymLongrightarrow}\ \isavar{ent}\ \isavar{{\isasymDelta}}\ {\isacharparenleft}{\kern0pt}\isaconst{gzms}\ {\isacharparenleft}{\kern0pt}\isavar{x}\ {\isacharhash}{\kern0pt}\ \isavar{ts}{\isacharparenright}{\kern0pt}\ {\isasymdownharpoonleft}\ \isavar{b}{\isacharparenright}{\kern0pt}}%
}%
\SNIP{Hybrids-Paper-Statements:thm:gz-allI-ms+3-0}{%
\isakeywordONE{thm}\isamarkupfalse%
\ gz{\isacharunderscore}{\kern0pt}allI{\isacharunderscore}{\kern0pt}ms%
\isanewline%
}%
\SNIP{Hybrids-Paper-Statements:thm:gz-allI-ms+3-1}{%
\isa{{\isasymlbrakk}\isaconst{gset}\ \isavar{sS}\ \isavar{sEq}\ \isavar{sMem}\ \isavar{sAll}\ \isavar{ent}{\isacharsemicolon}{\kern0pt}\ \isaconst{wfc}\ \isavar{{\isasymDelta}}{\isacharsemicolon}{\kern0pt}\ {\isasymAnd}\isabound{{\isasymDelta}{\isacharprime}{\kern0pt}}\ \isabound{x}{\isachardot}{\kern0pt}\ {\isasymlbrakk}\isaconst{wfc}\ \isabound{{\isasymDelta}{\isacharprime}{\kern0pt}}{\isacharsemicolon}{\kern0pt}\ {\isasymAnd}\isabound{{\isasymphi}}{\isachardot}{\kern0pt}\ \isavar{ent}\ \isavar{{\isasymDelta}}\ \isabound{{\isasymphi}}\ {\isasymLongrightarrow}\ \isavar{ent}\ \isabound{{\isasymDelta}{\isacharprime}{\kern0pt}}\ \isabound{{\isasymphi}}{\isacharsemicolon}{\kern0pt}\ \isavar{ent}\ \isabound{{\isasymDelta}{\isacharprime}{\kern0pt}}\ {\isacharparenleft}{\kern0pt}\isavar{sS}\ \isabound{x}{\isacharparenright}{\kern0pt}{\isasymrbrakk}\ {\isasymLongrightarrow}\ \isavar{ent}\ \isabound{{\isasymDelta}{\isacharprime}{\kern0pt}}\ {\isacharparenleft}{\kern0pt}\isaconst{gzms}\ {\isacharparenleft}{\kern0pt}\isabound{x}\ {\isacharhash}{\kern0pt}\ \isavar{ts}{\isacharparenright}{\kern0pt}\ {\isasymdownharpoonleft}\ \isavar{b}{\isacharparenright}{\kern0pt}{\isasymrbrakk}\ {\isasymLongrightarrow}\ \isavar{ent}\ \isavar{{\isasymDelta}}\ {\isacharparenleft}{\kern0pt}\isaconst{gzms}\ \isavar{ts}\ {\isasymdownharpoonleft}\ \isavar{sAll}\ {\isacharparenleft}{\kern0pt}\isactrlbold {\isasymlambda}\isavar{b}{\isacharparenright}{\kern0pt}{\isacharparenright}{\kern0pt}}%
}%
\SNIP{Hybrids-Paper-Statements:thm:gz-bexE-fr+3-0}{%
\isakeywordONE{thm}\isamarkupfalse%
\ gz{\isacharunderscore}{\kern0pt}bexE{\isacharunderscore}{\kern0pt}fr%
\isanewline%
}%
\SNIP{Hybrids-Paper-Statements:thm:gz-bexE-fr+3-1}{%
\isa{{\isasymlbrakk}\isaconst{gset}\ \isavar{sS}\ \isavar{sEq}\ \isavar{sMem}\ \isavar{sAll}\ \isavar{ent}{\isacharsemicolon}{\kern0pt}\ \isaconst{wfc}\ \isavar{{\isasymDelta}}{\isacharsemicolon}{\kern0pt}\ \isavar{ent}\ \isavar{{\isasymDelta}}\ {\isacharparenleft}{\kern0pt}\isaconst{gset{\isacharunderscore}{\kern0pt}ops{\isachardot}{\kern0pt}sBex}\ \isavar{sMem}\ \isavar{sAll}\ \isavar{a}\ \isavar{g}{\isacharparenright}{\kern0pt}{\isacharsemicolon}{\kern0pt}\ {\isasymAnd}\isabound{{\isasymDelta}{\isacharprime}{\kern0pt}}\ \isabound{x}{\isachardot}{\kern0pt}\ {\isasymlbrakk}\isaconst{wfc}\ \isabound{{\isasymDelta}{\isacharprime}{\kern0pt}}{\isacharsemicolon}{\kern0pt}\ {\isasymAnd}\isabound{{\isasymphi}}{\isachardot}{\kern0pt}\ \isavar{ent}\ \isavar{{\isasymDelta}}\ \isabound{{\isasymphi}}\ {\isasymLongrightarrow}\ \isavar{ent}\ \isabound{{\isasymDelta}{\isacharprime}{\kern0pt}}\ \isabound{{\isasymphi}}{\isacharsemicolon}{\kern0pt}\ \isavar{ent}\ \isabound{{\isasymDelta}{\isacharprime}{\kern0pt}}\ {\isacharparenleft}{\kern0pt}\isavar{sS}\ \isabound{x}{\isacharparenright}{\kern0pt}{\isacharsemicolon}{\kern0pt}\ \isavar{ent}\ \isabound{{\isasymDelta}{\isacharprime}{\kern0pt}}\ {\isacharparenleft}{\kern0pt}\isavar{sMem}\ \isabound{x}\ \isavar{a}{\isacharparenright}{\kern0pt}{\isacharsemicolon}{\kern0pt}\ \isavar{ent}\ \isabound{{\isasymDelta}{\isacharprime}{\kern0pt}}\ {\isacharparenleft}{\kern0pt}\isavar{g}\ \isactrlbold {\isasymcdot}\ \isabound{x}{\isacharparenright}{\kern0pt}{\isasymrbrakk}\ {\isasymLongrightarrow}\ \isavar{ent}\ \isabound{{\isasymDelta}{\isacharprime}{\kern0pt}}\ \isavar{G}{\isasymrbrakk}\ {\isasymLongrightarrow}\ \isavar{ent}\ \isavar{{\isasymDelta}}\ \isavar{G}}%
}%
\SNIP{Hybrids-Paper-Statements:thm:gz-exE-ms+3-0}{%
\isakeywordONE{thm}\isamarkupfalse%
\ gz{\isacharunderscore}{\kern0pt}exE{\isacharunderscore}{\kern0pt}ms%
\isanewline%
}%
\SNIP{Hybrids-Paper-Statements:thm:gz-exE-ms+3-1}{%
\isa{{\isasymlbrakk}\isaconst{gset}\ \isavar{sS}\ \isavar{sEq}\ \isavar{sMem}\ \isavar{sAll}\ \isavar{ent}{\isacharsemicolon}{\kern0pt}\ \isaconst{wfc}\ \isavar{{\isasymDelta}}{\isacharsemicolon}{\kern0pt}\ \isavar{ent}\ \isavar{{\isasymDelta}}\ {\isacharparenleft}{\kern0pt}\isaconst{gzms}\ \isavar{ts}\ {\isasymdownharpoonleft}\ {\isacharparenleft}{\kern0pt}\isactrlbold {\isasymnot}\isavar{sAll}\ {\isacharparenleft}{\kern0pt}\isactrlbold {\isasymlambda}{\isacharparenleft}{\kern0pt}\isactrlbold {\isasymnot}\isavar{c}{\isacharparenright}{\kern0pt}{\isacharparenright}{\kern0pt}{\isacharparenright}{\kern0pt}{\isacharparenright}{\kern0pt}{\isacharsemicolon}{\kern0pt}\ {\isasymAnd}\isabound{{\isasymDelta}{\isacharprime}{\kern0pt}}\ \isabound{x}{\isachardot}{\kern0pt}\ {\isasymlbrakk}\isaconst{wfc}\ \isabound{{\isasymDelta}{\isacharprime}{\kern0pt}}{\isacharsemicolon}{\kern0pt}\ {\isasymAnd}\isabound{{\isasymphi}}{\isachardot}{\kern0pt}\ \isavar{ent}\ \isavar{{\isasymDelta}}\ \isabound{{\isasymphi}}\ {\isasymLongrightarrow}\ \isavar{ent}\ \isabound{{\isasymDelta}{\isacharprime}{\kern0pt}}\ \isabound{{\isasymphi}}{\isacharsemicolon}{\kern0pt}\ \isavar{ent}\ \isabound{{\isasymDelta}{\isacharprime}{\kern0pt}}\ {\isacharparenleft}{\kern0pt}\isavar{sS}\ \isabound{x}{\isacharparenright}{\kern0pt}{\isacharsemicolon}{\kern0pt}\ \isavar{ent}\ \isabound{{\isasymDelta}{\isacharprime}{\kern0pt}}\ {\isacharparenleft}{\kern0pt}\isaconst{gzms}\ {\isacharparenleft}{\kern0pt}\isabound{x}\ {\isacharhash}{\kern0pt}\ \isavar{ts}{\isacharparenright}{\kern0pt}\ {\isasymdownharpoonleft}\ \isavar{c}{\isacharparenright}{\kern0pt}{\isasymrbrakk}\ {\isasymLongrightarrow}\ \isavar{ent}\ \isabound{{\isasymDelta}{\isacharprime}{\kern0pt}}\ \isavar{G}{\isasymrbrakk}\ {\isasymLongrightarrow}\ \isavar{ent}\ \isavar{{\isasymDelta}}\ \isavar{G}}%
}%
\SNIP{Hybrids-Paper-Statements:thm:gz-exI-ms+3-0}{%
\isakeywordONE{thm}\isamarkupfalse%
\ gz{\isacharunderscore}{\kern0pt}exI{\isacharunderscore}{\kern0pt}ms%
\isanewline%
}%
\SNIP{Hybrids-Paper-Statements:thm:gz-exI-ms+3-1}{%
\isa{{\isasymlbrakk}\isaconst{gset}\ \isavar{sS}\ \isavar{sEq}\ \isavar{sMem}\ \isavar{sAll}\ \isavar{ent}{\isacharsemicolon}{\kern0pt}\ \isavar{ent}\ \isavar{{\isasymDelta}}\ {\isacharparenleft}{\kern0pt}\isaconst{gzms}\ {\isacharparenleft}{\kern0pt}\isavar{x}\ {\isacharhash}{\kern0pt}\ \isavar{ts}{\isacharparenright}{\kern0pt}\ {\isasymdownharpoonleft}\ \isavar{c}{\isacharparenright}{\kern0pt}{\isacharsemicolon}{\kern0pt}\ \isavar{ent}\ \isavar{{\isasymDelta}}\ {\isacharparenleft}{\kern0pt}\isavar{sS}\ \isavar{x}{\isacharparenright}{\kern0pt}{\isasymrbrakk}\ {\isasymLongrightarrow}\ \isavar{ent}\ \isavar{{\isasymDelta}}\ {\isacharparenleft}{\kern0pt}\isaconst{gzms}\ \isavar{ts}\ {\isasymdownharpoonleft}\ {\isacharparenleft}{\kern0pt}\isactrlbold {\isasymnot}\isavar{sAll}\ {\isacharparenleft}{\kern0pt}\isactrlbold {\isasymlambda}{\isacharparenleft}{\kern0pt}\isactrlbold {\isasymnot}\isavar{c}{\isacharparenright}{\kern0pt}{\isacharparenright}{\kern0pt}{\isacharparenright}{\kern0pt}{\isacharparenright}{\kern0pt}}%
}%
\SNIP{Hybrids-Paper-Statements:thm:gz-ex-shape-I+3-0}{%
\isakeywordONE{thm}\isamarkupfalse%
\ gz{\isacharunderscore}{\kern0pt}ex{\isacharunderscore}{\kern0pt}shape{\isacharunderscore}{\kern0pt}I%
\isanewline%
}%
\SNIP{Hybrids-Paper-Statements:thm:gz-ex-shape-I+3-1}{%
\isa{{\isasymlbrakk}\isaconst{gset}\ \isavar{sS}\ \isavar{sEq}\ \isavar{sMem}\ \isavar{sAll}\ \isavar{ent}{\isacharsemicolon}{\kern0pt}\ \isavar{ent}\ \isavar{{\isasymDelta}}\ {\isacharparenleft}{\kern0pt}\isaconst{bsub}\ \isavar{a}\ \isavar{c}{\isacharparenright}{\kern0pt}{\isacharsemicolon}{\kern0pt}\ \isavar{ent}\ \isavar{{\isasymDelta}}\ {\isacharparenleft}{\kern0pt}\isavar{sS}\ \isavar{a}{\isacharparenright}{\kern0pt}{\isasymrbrakk}\ {\isasymLongrightarrow}\ \isavar{ent}\ \isavar{{\isasymDelta}}\ {\isacharparenleft}{\kern0pt}\isactrlbold {\isasymnot}\isavar{sAll}\ {\isacharparenleft}{\kern0pt}\isactrlbold {\isasymlambda}{\isacharparenleft}{\kern0pt}\isactrlbold {\isasymnot}\isavar{c}{\isacharparenright}{\kern0pt}{\isacharparenright}{\kern0pt}{\isacharparenright}{\kern0pt}}%
}%
\SNIP{Hybrids-Paper-Statements:thm:gz-ex-shape-sEx+3-0}{%
\isakeywordONE{thm}\isamarkupfalse%
\ gz{\isacharunderscore}{\kern0pt}ex{\isacharunderscore}{\kern0pt}shape{\isacharunderscore}{\kern0pt}sEx%
\isanewline%
}%
\SNIP{Hybrids-Paper-Statements:thm:gz-ex-shape-sEx+3-1}{%
\isa{{\isasymlbrakk}\isaconst{gset}\ \isavar{sS}\ \isavar{sEq}\ \isavar{sMem}\ \isavar{sAll}\ \isavar{ent}{\isacharsemicolon}{\kern0pt}\ \isavar{ent}\ \isavar{{\isasymDelta}}\ {\isacharparenleft}{\kern0pt}\isactrlbold {\isasymnot}\isavar{sAll}\ {\isacharparenleft}{\kern0pt}\isactrlbold {\isasymlambda}{\isacharparenleft}{\kern0pt}\isactrlbold {\isasymnot}\isavar{c}{\isacharparenright}{\kern0pt}{\isacharparenright}{\kern0pt}{\isacharparenright}{\kern0pt}{\isasymrbrakk}\ {\isasymLongrightarrow}\ \isavar{ent}\ \isavar{{\isasymDelta}}\ {\isacharparenleft}{\kern0pt}\isaconst{gset{\isacharunderscore}{\kern0pt}ops{\isachardot}{\kern0pt}sEx}\ \isavar{sAll}\ {\isacharparenleft}{\kern0pt}\isactrlbold {\isasymlambda}\isavar{c}{\isacharparenright}{\kern0pt}{\isacharparenright}{\kern0pt}}%
}%
\SNIP{Hybrids-Paper-Statements:thm:gz-negI-shape+3-0}{%
\isakeywordONE{thm}\isamarkupfalse%
\ gz{\isacharunderscore}{\kern0pt}negI{\isacharunderscore}{\kern0pt}shape%
\isanewline%
}%
\SNIP{Hybrids-Paper-Statements:thm:gz-negI-shape+3-1}{%
\isa{{\isasymlbrakk}\isaconst{gset}\ \isavar{sS}\ \isavar{sEq}\ \isavar{sMem}\ \isavar{sAll}\ \isavar{ent}{\isacharsemicolon}{\kern0pt}\ \isavar{ent}\ \isavar{{\isasymDelta}}\ {\isacharparenleft}{\kern0pt}\isavar{a}\ \isactrlbold B{\isacharparenright}{\kern0pt}{\isacharsemicolon}{\kern0pt}\ \isavar{ent}\ {\isacharparenleft}{\kern0pt}\isavar{a}\ {\isasymtriangleright}\ \isavar{{\isasymDelta}}{\isacharparenright}{\kern0pt}\ \isavar{b}{\isacharsemicolon}{\kern0pt}\ \isavar{ent}\ {\isacharparenleft}{\kern0pt}\isavar{a}\ {\isasymtriangleright}\ \isavar{{\isasymDelta}}{\isacharparenright}{\kern0pt}\ {\isacharparenleft}{\kern0pt}\isactrlbold {\isasymnot}\isavar{b}{\isacharparenright}{\kern0pt}{\isasymrbrakk}\ {\isasymLongrightarrow}\ \isavar{ent}\ \isavar{{\isasymDelta}}\ {\isacharparenleft}{\kern0pt}\isactrlbold {\isasymnot}\isavar{a}{\isacharparenright}{\kern0pt}}%
}%
\SNIP{Hybrids-Paper-Statements:context:gsetW-bati+1-0}{%
\isakeywordONE{context}\isamarkupfalse%
\ gsetW{\isacharunderscore}{\kern0pt}bati%
}%
\SNIP{Hybrids-Paper-Statements:thm:gs-bati+2-0}{%
\isakeywordONE{thm}\isamarkupfalse%
\ gs{\isacharunderscore}{\kern0pt}bati%
\isanewline%
}%
\SNIP{Hybrids-Paper-Statements:thm:gs-bati+2-1}{%
\isa{{\isasymlbrakk}\isaconst{gsetW{\isacharunderscore}{\kern0pt}bati}\ \isavar{sS}\ \isavar{sEq}\ \isavar{sMem}\ \isavar{sAll}\ \isavar{W}\ \isavar{HS}\ \isavar{ent}{\isacharsemicolon}{\kern0pt}\ \isavar{ent}\ \isavar{{\isasymGamma}}\ {\isacharparenleft}{\kern0pt}\isavar{sS}\ \isavar{a}{\isacharparenright}{\kern0pt}{\isacharsemicolon}{\kern0pt}\ \isavar{ent}\ \isavar{{\isasymGamma}}\ {\isacharparenleft}{\kern0pt}\isaconst{gset{\isacharunderscore}{\kern0pt}ops{\isachardot}{\kern0pt}sBall}\ \isavar{sMem}\ \isavar{sAll}\ \isavar{a}\ {\isacharparenleft}{\kern0pt}\isactrlbold {\isasymlambda}{\isacharparenleft}{\kern0pt}{\isacharparenleft}{\kern0pt}{\isasymupharpoonleft}\isavar{f}{\isacharparenright}{\kern0pt}\ \isactrlbold {\isasymcdot}\ \isactrlbold v\isactrlsub {\isadigit{0}}\ \isactrlbold B{\isacharparenright}{\kern0pt}{\isacharparenright}{\kern0pt}{\isacharparenright}{\kern0pt}{\isasymrbrakk}\ {\isasymLongrightarrow}\ \isavar{ent}\ \isavar{{\isasymGamma}}\ {\isacharparenleft}{\kern0pt}\isaconst{gset{\isacharunderscore}{\kern0pt}ops{\isachardot}{\kern0pt}sBall}\ \isavar{sMem}\ \isavar{sAll}\ \isavar{a}\ \isavar{f}\ \isactrlbold B{\isacharparenright}{\kern0pt}}%
}%
\SNIP{Hybrids-Paper-Statements:context:gset-bati+1-0}{%
\isakeywordONE{context}\isamarkupfalse%
\ gset{\isacharunderscore}{\kern0pt}bati%
}%
\SNIP{Hybrids-Paper-Statements:thm:gs-bati+3-0}{%
\isakeywordONE{thm}\isamarkupfalse%
\ gs{\isacharunderscore}{\kern0pt}bati%
\isanewline%
}%
\SNIP{Hybrids-Paper-Statements:thm:gs-bati+3-1}{%
\isa{{\isasymlbrakk}\isaconst{gset{\isacharunderscore}{\kern0pt}bati}\ \isavar{sS}\ \isavar{sEq}\ \isavar{sMem}\ \isavar{sAll}\ \isavar{ent}{\isacharsemicolon}{\kern0pt}\ \isavar{ent}\ \isavar{{\isasymGamma}}\ {\isacharparenleft}{\kern0pt}\isavar{sS}\ \isavar{a}{\isacharparenright}{\kern0pt}{\isacharsemicolon}{\kern0pt}\ \isavar{ent}\ \isavar{{\isasymGamma}}\ {\isacharparenleft}{\kern0pt}\isaconst{gset{\isacharunderscore}{\kern0pt}ops{\isachardot}{\kern0pt}sBall}\ \isavar{sMem}\ \isavar{sAll}\ \isavar{a}\ {\isacharparenleft}{\kern0pt}\isactrlbold {\isasymlambda}{\isacharparenleft}{\kern0pt}{\isacharparenleft}{\kern0pt}{\isasymupharpoonleft}\isavar{f}{\isacharparenright}{\kern0pt}\ \isactrlbold {\isasymcdot}\ \isactrlbold v\isactrlsub {\isadigit{0}}\ \isactrlbold B{\isacharparenright}{\kern0pt}{\isacharparenright}{\kern0pt}{\isacharparenright}{\kern0pt}{\isasymrbrakk}\ {\isasymLongrightarrow}\ \isavar{ent}\ \isavar{{\isasymGamma}}\ {\isacharparenleft}{\kern0pt}\isaconst{gset{\isacharunderscore}{\kern0pt}ops{\isachardot}{\kern0pt}sBall}\ \isavar{sMem}\ \isavar{sAll}\ \isavar{a}\ \isavar{f}\ \isactrlbold B{\isacharparenright}{\kern0pt}}%
}%
\SNIP{Hybrids-Paper-Statements:context:gsetW-choice+1-0}{%
\isakeywordONE{context}\isamarkupfalse%
\ gsetW{\isacharunderscore}{\kern0pt}choice%
}%
\SNIP{Hybrids-Paper-Statements:thm:gs-ch-S+2-0}{%
\isakeywordONE{thm}\isamarkupfalse%
\ gs{\isacharunderscore}{\kern0pt}ch{\isacharunderscore}{\kern0pt}S%
\isanewline%
}%
\SNIP{Hybrids-Paper-Statements:thm:gs-ch-S+2-1}{%
\isa{{\isasymlbrakk}\isaconst{gsetW{\isacharunderscore}{\kern0pt}choice}\ \isavar{sS}\ \isavar{sEq}\ \isavar{sMem}\ \isavar{sAll}\ \isavar{W}\ \isavar{HS}\ \isavar{ent}\ \isavar{sCh}{\isacharsemicolon}{\kern0pt}\ \isavar{ent}\ \isavar{{\isasymGamma}}\ {\isacharparenleft}{\kern0pt}\isavar{sAll}\ {\isacharparenleft}{\kern0pt}\isactrlbold {\isasymlambda}{\isacharparenleft}{\kern0pt}{\isacharparenleft}{\kern0pt}{\isasymupharpoonleft}\isavar{f}{\isacharparenright}{\kern0pt}\ \isactrlbold {\isasymcdot}\ \isactrlbold v\isactrlsub {\isadigit{0}}\ \isactrlbold B{\isacharparenright}{\kern0pt}{\isacharparenright}{\kern0pt}{\isacharparenright}{\kern0pt}{\isacharsemicolon}{\kern0pt}\ \isavar{ent}\ \isavar{{\isasymGamma}}\ {\isacharparenleft}{\kern0pt}\isaconst{gset{\isacharunderscore}{\kern0pt}ops{\isachardot}{\kern0pt}sEx}\ \isavar{sAll}\ \isavar{f}{\isacharparenright}{\kern0pt}{\isasymrbrakk}\ {\isasymLongrightarrow}\ \isavar{ent}\ \isavar{{\isasymGamma}}\ {\isacharparenleft}{\kern0pt}\isavar{sS}\ {\isacharparenleft}{\kern0pt}\isavar{sCh}\ \isavar{f}{\isacharparenright}{\kern0pt}{\isacharparenright}{\kern0pt}}%
}%
\SNIP{Hybrids-Paper-Statements:thm:gs-ch-spec+2-0}{%
\isakeywordONE{thm}\isamarkupfalse%
\ gs{\isacharunderscore}{\kern0pt}ch{\isacharunderscore}{\kern0pt}spec%
\isanewline%
}%
\SNIP{Hybrids-Paper-Statements:thm:gs-ch-spec+2-1}{%
\isa{{\isasymlbrakk}\isaconst{gsetW{\isacharunderscore}{\kern0pt}choice}\ \isavar{sS}\ \isavar{sEq}\ \isavar{sMem}\ \isavar{sAll}\ \isavar{W}\ \isavar{HS}\ \isavar{ent}\ \isavar{sCh}{\isacharsemicolon}{\kern0pt}\ \isavar{ent}\ \isavar{{\isasymGamma}}\ {\isacharparenleft}{\kern0pt}\isavar{sAll}\ {\isacharparenleft}{\kern0pt}\isactrlbold {\isasymlambda}{\isacharparenleft}{\kern0pt}{\isacharparenleft}{\kern0pt}{\isasymupharpoonleft}\isavar{f}{\isacharparenright}{\kern0pt}\ \isactrlbold {\isasymcdot}\ \isactrlbold v\isactrlsub {\isadigit{0}}\ \isactrlbold B{\isacharparenright}{\kern0pt}{\isacharparenright}{\kern0pt}{\isacharparenright}{\kern0pt}{\isacharsemicolon}{\kern0pt}\ \isavar{ent}\ \isavar{{\isasymGamma}}\ {\isacharparenleft}{\kern0pt}\isaconst{gset{\isacharunderscore}{\kern0pt}ops{\isachardot}{\kern0pt}sEx}\ \isavar{sAll}\ \isavar{f}{\isacharparenright}{\kern0pt}{\isasymrbrakk}\ {\isasymLongrightarrow}\ \isavar{ent}\ \isavar{{\isasymGamma}}\ {\isacharparenleft}{\kern0pt}\isavar{f}\ \isactrlbold {\isasymcdot}\ \isavar{sCh}\ \isavar{f}{\isacharparenright}{\kern0pt}}%
}%
\SNIP{Hybrids-Paper-Statements:context:gset-choice+1-0}{%
\isakeywordONE{context}\isamarkupfalse%
\ gset{\isacharunderscore}{\kern0pt}choice%
}%
\SNIP{Hybrids-Paper-Statements:thm:gs-ch-S+3-0}{%
\isakeywordONE{thm}\isamarkupfalse%
\ gs{\isacharunderscore}{\kern0pt}ch{\isacharunderscore}{\kern0pt}S%
\isanewline%
}%
\SNIP{Hybrids-Paper-Statements:thm:gs-ch-S+3-1}{%
\isa{{\isasymlbrakk}\isaconst{gset{\isacharunderscore}{\kern0pt}choice}\ \isavar{sS}\ \isavar{sEq}\ \isavar{sMem}\ \isavar{sAll}\ \isavar{ent}\ \isavar{sCh}{\isacharsemicolon}{\kern0pt}\ \isavar{ent}\ \isavar{{\isasymGamma}}\ {\isacharparenleft}{\kern0pt}\isavar{sAll}\ {\isacharparenleft}{\kern0pt}\isactrlbold {\isasymlambda}{\isacharparenleft}{\kern0pt}{\isacharparenleft}{\kern0pt}{\isasymupharpoonleft}\isavar{f}{\isacharparenright}{\kern0pt}\ \isactrlbold {\isasymcdot}\ \isactrlbold v\isactrlsub {\isadigit{0}}\ \isactrlbold B{\isacharparenright}{\kern0pt}{\isacharparenright}{\kern0pt}{\isacharparenright}{\kern0pt}{\isacharsemicolon}{\kern0pt}\ \isavar{ent}\ \isavar{{\isasymGamma}}\ {\isacharparenleft}{\kern0pt}\isaconst{gset{\isacharunderscore}{\kern0pt}ops{\isachardot}{\kern0pt}sEx}\ \isavar{sAll}\ \isavar{f}{\isacharparenright}{\kern0pt}{\isasymrbrakk}\ {\isasymLongrightarrow}\ \isavar{ent}\ \isavar{{\isasymGamma}}\ {\isacharparenleft}{\kern0pt}\isavar{sS}\ {\isacharparenleft}{\kern0pt}\isavar{sCh}\ \isavar{f}{\isacharparenright}{\kern0pt}{\isacharparenright}{\kern0pt}}%
}%
\SNIP{Hybrids-Paper-Statements:thm:gs-ch-spec+3-0}{%
\isakeywordONE{thm}\isamarkupfalse%
\ gs{\isacharunderscore}{\kern0pt}ch{\isacharunderscore}{\kern0pt}spec%
\isanewline%
}%
\SNIP{Hybrids-Paper-Statements:thm:gs-ch-spec+3-1}{%
\isa{{\isasymlbrakk}\isaconst{gset{\isacharunderscore}{\kern0pt}choice}\ \isavar{sS}\ \isavar{sEq}\ \isavar{sMem}\ \isavar{sAll}\ \isavar{ent}\ \isavar{sCh}{\isacharsemicolon}{\kern0pt}\ \isavar{ent}\ \isavar{{\isasymGamma}}\ {\isacharparenleft}{\kern0pt}\isavar{sAll}\ {\isacharparenleft}{\kern0pt}\isactrlbold {\isasymlambda}{\isacharparenleft}{\kern0pt}{\isacharparenleft}{\kern0pt}{\isasymupharpoonleft}\isavar{f}{\isacharparenright}{\kern0pt}\ \isactrlbold {\isasymcdot}\ \isactrlbold v\isactrlsub {\isadigit{0}}\ \isactrlbold B{\isacharparenright}{\kern0pt}{\isacharparenright}{\kern0pt}{\isacharparenright}{\kern0pt}{\isacharsemicolon}{\kern0pt}\ \isavar{ent}\ \isavar{{\isasymGamma}}\ {\isacharparenleft}{\kern0pt}\isaconst{gset{\isacharunderscore}{\kern0pt}ops{\isachardot}{\kern0pt}sEx}\ \isavar{sAll}\ \isavar{f}{\isacharparenright}{\kern0pt}{\isasymrbrakk}\ {\isasymLongrightarrow}\ \isavar{ent}\ \isavar{{\isasymGamma}}\ {\isacharparenleft}{\kern0pt}\isavar{f}\ \isactrlbold {\isasymcdot}\ \isavar{sCh}\ \isavar{f}{\isacharparenright}{\kern0pt}}%
}%
\SNIP{Hybrids-Paper-Statements:context:gset-empty+1-0}{%
\isakeywordONE{context}\isamarkupfalse%
\ gset{\isacharunderscore}{\kern0pt}empty%
}%
\SNIP{Hybrids-Paper-Statements:thm:gs-emp-S+3-0}{%
\isakeywordONE{thm}\isamarkupfalse%
\ gs{\isacharunderscore}{\kern0pt}emp{\isacharunderscore}{\kern0pt}S%
\isanewline%
}%
\SNIP{Hybrids-Paper-Statements:thm:gs-emp-S+3-1}{%
\isa{\isaconst{gset{\isacharunderscore}{\kern0pt}empty}\ \isavar{sS}\ \isavar{sEq}\ \isavar{sMem}\ \isavar{sAll}\ \isavar{ent}\ \isavar{sEmp}\ {\isasymLongrightarrow}\ \isavar{ent}\ \isavar{{\isasymGamma}}\ {\isacharparenleft}{\kern0pt}\isavar{sS}\ \isavar{sEmp}{\isacharparenright}{\kern0pt}}%
}%
\SNIP{Hybrids-Paper-Statements:thm:gs-emp-nmem+3-0}{%
\isakeywordONE{thm}\isamarkupfalse%
\ gs{\isacharunderscore}{\kern0pt}emp{\isacharunderscore}{\kern0pt}nmem%
\isanewline%
}%
\SNIP{Hybrids-Paper-Statements:thm:gs-emp-nmem+3-1}{%
\isa{{\isasymlbrakk}\isaconst{gset{\isacharunderscore}{\kern0pt}empty}\ \isavar{sS}\ \isavar{sEq}\ \isavar{sMem}\ \isavar{sAll}\ \isavar{ent}\ \isavar{sEmp}{\isacharsemicolon}{\kern0pt}\ \isavar{ent}\ \isavar{{\isasymGamma}}\ {\isacharparenleft}{\kern0pt}\isavar{sS}\ \isavar{x}{\isacharparenright}{\kern0pt}{\isasymrbrakk}\ {\isasymLongrightarrow}\ \isavar{ent}\ \isavar{{\isasymGamma}}\ {\isacharparenleft}{\kern0pt}\isactrlbold {\isasymnot}\isavar{sMem}\ \isavar{x}\ \isavar{sEmp}{\isacharparenright}{\kern0pt}}%
}%
\SNIP{Hybrids-Paper-Statements:thm:gz-strengthen+3-0}{%
\isakeywordONE{thm}\isamarkupfalse%
\ gz{\isacharunderscore}{\kern0pt}strengthen%
\isanewline%
}%
\SNIP{Hybrids-Paper-Statements:thm:gz-strengthen+3-1}{%
\isa{{\isasymlbrakk}\isaconst{gset{\isacharunderscore}{\kern0pt}empty}\ \isavar{sS}\ \isavar{sEq}\ \isavar{sMem}\ \isavar{sAll}\ \isavar{ent}\ \isavar{sEmp}{\isacharsemicolon}{\kern0pt}\ \isavar{ent}\ {\isacharparenleft}{\kern0pt}\isavar{sS}\ {\isacharparenleft}{\kern0pt}\isaconst{trmVar}\ \isavar{j}{\isacharparenright}{\kern0pt}\ {\isasymtriangleright}\ \isavar{{\isasymDelta}}{\isacharparenright}{\kern0pt}\ \isavar{c}{\isacharsemicolon}{\kern0pt}\ {\isasymnot}\ \isaconst{free}\ \isavar{j}\ \isavar{{\isasymDelta}}{\isacharsemicolon}{\kern0pt}\ {\isasymnot}\ \isaconst{free}\ \isavar{j}\ \isavar{c}{\isacharsemicolon}{\kern0pt}\ \isaconst{wfc}\ {\isacharparenleft}{\kern0pt}\isavar{sS}\ {\isacharparenleft}{\kern0pt}\isaconst{trmVar}\ \isavar{j}{\isacharparenright}{\kern0pt}\ {\isasymtriangleright}\ \isavar{{\isasymDelta}}{\isacharparenright}{\kern0pt}{\isasymrbrakk}\ {\isasymLongrightarrow}\ \isavar{ent}\ \isavar{{\isasymDelta}}\ \isavar{c}}%
}%
\SNIP{Hybrids-Paper-Statements:context:gsetW-conv+1-0}{%
\isakeywordONE{context}\isamarkupfalse%
\ gsetW{\isacharunderscore}{\kern0pt}conv%
}%
\SNIP{Hybrids-Paper-Statements:thm:gs-eq-conv+2-0}{%
\isakeywordONE{thm}\isamarkupfalse%
\ gs{\isacharunderscore}{\kern0pt}eq{\isacharunderscore}{\kern0pt}conv%
\isanewline%
}%
\SNIP{Hybrids-Paper-Statements:thm:gs-eq-conv+2-1}{%
\isa{{\isasymlbrakk}\isaconst{gsetW{\isacharunderscore}{\kern0pt}conv}\ \isavar{sS}\ \isavar{sEq}\ \isavar{sMem}\ \isavar{sAll}\ \isavar{W}\ \isavar{HS}\ \isavar{ent}{\isacharsemicolon}{\kern0pt}\ \isavar{HS}\ \isavar{t}\ \isavar{t{\isacharprime}{\kern0pt}}{\isacharsemicolon}{\kern0pt}\ \isavar{ent}\ \isavar{{\isasymGamma}}\ {\isacharparenleft}{\kern0pt}\isavar{sS}\ \isavar{t{\isacharprime}{\kern0pt}}{\isacharparenright}{\kern0pt}{\isasymrbrakk}\ {\isasymLongrightarrow}\ \isavar{ent}\ \isavar{{\isasymGamma}}\ {\isacharparenleft}{\kern0pt}\isavar{sEq}\ \isavar{t}\ \isavar{t{\isacharprime}{\kern0pt}}{\isacharparenright}{\kern0pt}}%
}%
\SNIP{Hybrids-Paper-Statements:context:gset-conv+1-0}{%
\isakeywordONE{context}\isamarkupfalse%
\ gset{\isacharunderscore}{\kern0pt}conv%
}%
\SNIP{Hybrids-Paper-Statements:thm:gs-eq-conv+3-0}{%
\isakeywordONE{thm}\isamarkupfalse%
\ gs{\isacharunderscore}{\kern0pt}eq{\isacharunderscore}{\kern0pt}conv%
\isanewline%
}%
\SNIP{Hybrids-Paper-Statements:thm:gs-eq-conv+3-1}{%
\isa{{\isasymlbrakk}\isaconst{gset{\isacharunderscore}{\kern0pt}conv}\ \isavar{sS}\ \isavar{sEq}\ \isavar{sMem}\ \isavar{sAll}\ \isavar{ent}{\isacharsemicolon}{\kern0pt}\ \isaconst{hstep}\ \isavar{t}\ \isavar{t{\isacharprime}{\kern0pt}}{\isacharsemicolon}{\kern0pt}\ \isavar{ent}\ \isavar{{\isasymGamma}}\ {\isacharparenleft}{\kern0pt}\isavar{sS}\ \isavar{t{\isacharprime}{\kern0pt}}{\isacharparenright}{\kern0pt}{\isasymrbrakk}\ {\isasymLongrightarrow}\ \isavar{ent}\ \isavar{{\isasymGamma}}\ {\isacharparenleft}{\kern0pt}\isavar{sEq}\ \isavar{t}\ \isavar{t{\isacharprime}{\kern0pt}}{\isacharparenright}{\kern0pt}}%
}%
\SNIP{Hybrids-Paper-Statements:context:gsetW-ext+1-0}{%
\isakeywordONE{context}\isamarkupfalse%
\ gsetW{\isacharunderscore}{\kern0pt}ext%
}%
\SNIP{Hybrids-Paper-Statements:thm:gs-ext+2-0}{%
\isakeywordONE{thm}\isamarkupfalse%
\ gs{\isacharunderscore}{\kern0pt}ext%
\isanewline%
}%
\SNIP{Hybrids-Paper-Statements:thm:gs-ext+2-1}{%
\isa{{\isasymlbrakk}\isaconst{gsetW{\isacharunderscore}{\kern0pt}ext}\ \isavar{sS}\ \isavar{sEq}\ \isavar{sMem}\ \isavar{sAll}\ \isavar{W}\ \isavar{HS}\ \isavar{ent}{\isacharsemicolon}{\kern0pt}\ \isavar{ent}\ \isavar{{\isasymGamma}}\ {\isacharparenleft}{\kern0pt}\isavar{sS}\ \isavar{a}{\isacharparenright}{\kern0pt}{\isacharsemicolon}{\kern0pt}\ \isavar{ent}\ \isavar{{\isasymGamma}}\ {\isacharparenleft}{\kern0pt}\isavar{sS}\ \isavar{b}{\isacharparenright}{\kern0pt}{\isacharsemicolon}{\kern0pt}\ \isavar{ent}\ \isavar{{\isasymGamma}}\ {\isacharparenleft}{\kern0pt}\isavar{sAll}\ {\isacharparenleft}{\kern0pt}\isactrlbold {\isasymlambda}{\isacharparenleft}{\kern0pt}\isavar{sMem}\ \isactrlbold v\isactrlsub {\isadigit{0}}\ {\isacharparenleft}{\kern0pt}{\isasymupharpoonleft}\isavar{a}{\isacharparenright}{\kern0pt}\ \isactrlbold {\isasymlongleftrightarrow}\ \isavar{sMem}\ \isactrlbold v\isactrlsub {\isadigit{0}}\ {\isacharparenleft}{\kern0pt}{\isasymupharpoonleft}\isavar{b}{\isacharparenright}{\kern0pt}{\isacharparenright}{\kern0pt}{\isacharparenright}{\kern0pt}{\isacharparenright}{\kern0pt}{\isasymrbrakk}\ {\isasymLongrightarrow}\ \isavar{ent}\ \isavar{{\isasymGamma}}\ {\isacharparenleft}{\kern0pt}\isavar{sEq}\ \isavar{a}\ \isavar{b}{\isacharparenright}{\kern0pt}}%
}%
\SNIP{Hybrids-Paper-Statements:context:gset-ext+1-0}{%
\isakeywordONE{context}\isamarkupfalse%
\ gset{\isacharunderscore}{\kern0pt}ext%
}%
\SNIP{Hybrids-Paper-Statements:thm:gs-ext+3-0}{%
\isakeywordONE{thm}\isamarkupfalse%
\ gs{\isacharunderscore}{\kern0pt}ext%
\isanewline%
}%
\SNIP{Hybrids-Paper-Statements:thm:gs-ext+3-1}{%
\isa{{\isasymlbrakk}\isaconst{gset{\isacharunderscore}{\kern0pt}ext}\ \isavar{sS}\ \isavar{sEq}\ \isavar{sMem}\ \isavar{sAll}\ \isavar{ent}{\isacharsemicolon}{\kern0pt}\ \isavar{ent}\ \isavar{{\isasymGamma}}\ {\isacharparenleft}{\kern0pt}\isavar{sS}\ \isavar{a}{\isacharparenright}{\kern0pt}{\isacharsemicolon}{\kern0pt}\ \isavar{ent}\ \isavar{{\isasymGamma}}\ {\isacharparenleft}{\kern0pt}\isavar{sS}\ \isavar{b}{\isacharparenright}{\kern0pt}{\isacharsemicolon}{\kern0pt}\ \isavar{ent}\ \isavar{{\isasymGamma}}\ {\isacharparenleft}{\kern0pt}\isavar{sAll}\ {\isacharparenleft}{\kern0pt}\isactrlbold {\isasymlambda}{\isacharparenleft}{\kern0pt}\isavar{sMem}\ \isactrlbold v\isactrlsub {\isadigit{0}}\ {\isacharparenleft}{\kern0pt}{\isasymupharpoonleft}\isavar{a}{\isacharparenright}{\kern0pt}\ \isactrlbold {\isasymlongleftrightarrow}\ \isavar{sMem}\ \isactrlbold v\isactrlsub {\isadigit{0}}\ {\isacharparenleft}{\kern0pt}{\isasymupharpoonleft}\isavar{b}{\isacharparenright}{\kern0pt}{\isacharparenright}{\kern0pt}{\isacharparenright}{\kern0pt}{\isacharparenright}{\kern0pt}{\isasymrbrakk}\ {\isasymLongrightarrow}\ \isavar{ent}\ \isavar{{\isasymGamma}}\ {\isacharparenleft}{\kern0pt}\isavar{sEq}\ \isavar{a}\ \isavar{b}{\isacharparenright}{\kern0pt}}%
}%
\SNIP{Hybrids-Paper-Statements:context:gsetW-pow+1-0}{%
\isakeywordONE{context}\isamarkupfalse%
\ gsetW{\isacharunderscore}{\kern0pt}pow%
}%
\SNIP{Hybrids-Paper-Statements:thm:gs-pow-S+2-0}{%
\isakeywordONE{thm}\isamarkupfalse%
\ gs{\isacharunderscore}{\kern0pt}pow{\isacharunderscore}{\kern0pt}S%
\isanewline%
}%
\SNIP{Hybrids-Paper-Statements:thm:gs-pow-S+2-1}{%
\isa{{\isasymlbrakk}\isaconst{gsetW{\isacharunderscore}{\kern0pt}pow}\ \isavar{sS}\ \isavar{sEq}\ \isavar{sMem}\ \isavar{sAll}\ \isavar{W}\ \isavar{HS}\ \isavar{ent}\ \isavar{sPow}{\isacharsemicolon}{\kern0pt}\ \isavar{ent}\ \isavar{{\isasymGamma}}\ {\isacharparenleft}{\kern0pt}\isavar{sS}\ \isavar{a}{\isacharparenright}{\kern0pt}{\isasymrbrakk}\ {\isasymLongrightarrow}\ \isavar{ent}\ \isavar{{\isasymGamma}}\ {\isacharparenleft}{\kern0pt}\isavar{sS}\ {\isacharparenleft}{\kern0pt}\isavar{sPow}\ \isavar{a}{\isacharparenright}{\kern0pt}{\isacharparenright}{\kern0pt}}%
}%
\SNIP{Hybrids-Paper-Statements:thm:gs-pow-memI+2-0}{%
\isakeywordONE{thm}\isamarkupfalse%
\ gs{\isacharunderscore}{\kern0pt}pow{\isacharunderscore}{\kern0pt}memI%
\isanewline%
}%
\SNIP{Hybrids-Paper-Statements:thm:gs-pow-memI+2-1}{%
\isa{{\isasymlbrakk}\isaconst{gsetW{\isacharunderscore}{\kern0pt}pow}\ \isavar{sS}\ \isavar{sEq}\ \isavar{sMem}\ \isavar{sAll}\ \isavar{W}\ \isavar{HS}\ \isavar{ent}\ \isavar{sPow}{\isacharsemicolon}{\kern0pt}\ \isavar{ent}\ \isavar{{\isasymGamma}}\ {\isacharparenleft}{\kern0pt}\isavar{sS}\ \isavar{x}{\isacharparenright}{\kern0pt}{\isacharsemicolon}{\kern0pt}\ \isavar{ent}\ \isavar{{\isasymGamma}}\ {\isacharparenleft}{\kern0pt}\isaconst{gset{\isacharunderscore}{\kern0pt}ops{\isachardot}{\kern0pt}sSub}\ \isavar{sMem}\ \isavar{sAll}\ \isavar{x}\ \isavar{a}{\isacharparenright}{\kern0pt}{\isacharsemicolon}{\kern0pt}\ \isavar{ent}\ \isavar{{\isasymGamma}}\ {\isacharparenleft}{\kern0pt}\isavar{sS}\ \isavar{a}{\isacharparenright}{\kern0pt}{\isasymrbrakk}\ {\isasymLongrightarrow}\ \isavar{ent}\ \isavar{{\isasymGamma}}\ {\isacharparenleft}{\kern0pt}\isavar{sMem}\ \isavar{x}\ {\isacharparenleft}{\kern0pt}\isavar{sPow}\ \isavar{a}{\isacharparenright}{\kern0pt}{\isacharparenright}{\kern0pt}}%
}%
\SNIP{Hybrids-Paper-Statements:context:gset-pow+1-0}{%
\isakeywordONE{context}\isamarkupfalse%
\ gset{\isacharunderscore}{\kern0pt}pow%
}%
\SNIP{Hybrids-Paper-Statements:thm:gs-pow-S+3-0}{%
\isakeywordONE{thm}\isamarkupfalse%
\ gs{\isacharunderscore}{\kern0pt}pow{\isacharunderscore}{\kern0pt}S%
\isanewline%
}%
\SNIP{Hybrids-Paper-Statements:thm:gs-pow-S+3-1}{%
\isa{{\isasymlbrakk}\isaconst{gset{\isacharunderscore}{\kern0pt}pow}\ \isavar{sS}\ \isavar{sEq}\ \isavar{sMem}\ \isavar{sAll}\ \isavar{ent}\ \isavar{sPow}{\isacharsemicolon}{\kern0pt}\ \isavar{ent}\ \isavar{{\isasymGamma}}\ {\isacharparenleft}{\kern0pt}\isavar{sS}\ \isavar{a}{\isacharparenright}{\kern0pt}{\isasymrbrakk}\ {\isasymLongrightarrow}\ \isavar{ent}\ \isavar{{\isasymGamma}}\ {\isacharparenleft}{\kern0pt}\isavar{sS}\ {\isacharparenleft}{\kern0pt}\isavar{sPow}\ \isavar{a}{\isacharparenright}{\kern0pt}{\isacharparenright}{\kern0pt}}%
}%
\SNIP{Hybrids-Paper-Statements:thm:gs-pow-memI+3-0}{%
\isakeywordONE{thm}\isamarkupfalse%
\ gs{\isacharunderscore}{\kern0pt}pow{\isacharunderscore}{\kern0pt}memI%
\isanewline%
}%
\SNIP{Hybrids-Paper-Statements:thm:gs-pow-memI+3-1}{%
\isa{{\isasymlbrakk}\isaconst{gset{\isacharunderscore}{\kern0pt}pow}\ \isavar{sS}\ \isavar{sEq}\ \isavar{sMem}\ \isavar{sAll}\ \isavar{ent}\ \isavar{sPow}{\isacharsemicolon}{\kern0pt}\ \isavar{ent}\ \isavar{{\isasymGamma}}\ {\isacharparenleft}{\kern0pt}\isavar{sS}\ \isavar{x}{\isacharparenright}{\kern0pt}{\isacharsemicolon}{\kern0pt}\ \isavar{ent}\ \isavar{{\isasymGamma}}\ {\isacharparenleft}{\kern0pt}\isaconst{gset{\isacharunderscore}{\kern0pt}ops{\isachardot}{\kern0pt}sSub}\ \isavar{sMem}\ \isavar{sAll}\ \isavar{x}\ \isavar{a}{\isacharparenright}{\kern0pt}{\isacharsemicolon}{\kern0pt}\ \isavar{ent}\ \isavar{{\isasymGamma}}\ {\isacharparenleft}{\kern0pt}\isavar{sS}\ \isavar{a}{\isacharparenright}{\kern0pt}{\isasymrbrakk}\ {\isasymLongrightarrow}\ \isavar{ent}\ \isavar{{\isasymGamma}}\ {\isacharparenleft}{\kern0pt}\isavar{sMem}\ \isavar{x}\ {\isacharparenleft}{\kern0pt}\isavar{sPow}\ \isavar{a}{\isacharparenright}{\kern0pt}{\isacharparenright}{\kern0pt}}%
}%
\SNIP{Hybrids-Paper-Statements:context:gsetW-rep+1-0}{%
\isakeywordONE{context}\isamarkupfalse%
\ gsetW{\isacharunderscore}{\kern0pt}rep%
}%
\SNIP{Hybrids-Paper-Statements:thm:gs-rep-S+2-0}{%
\isakeywordONE{thm}\isamarkupfalse%
\ gs{\isacharunderscore}{\kern0pt}rep{\isacharunderscore}{\kern0pt}S%
\isanewline%
}%
\SNIP{Hybrids-Paper-Statements:thm:gs-rep-S+2-1}{%
\isa{{\isasymlbrakk}\isaconst{gsetW{\isacharunderscore}{\kern0pt}rep}\ \isavar{sS}\ \isavar{sEq}\ \isavar{sMem}\ \isavar{sAll}\ \isavar{W}\ \isavar{HS}\ \isavar{ent}\ \isavar{sRep}{\isacharsemicolon}{\kern0pt}\ \isavar{ent}\ \isavar{{\isasymGamma}}\ {\isacharparenleft}{\kern0pt}\isavar{sS}\ \isavar{a}{\isacharparenright}{\kern0pt}{\isacharsemicolon}{\kern0pt}\ \isavar{ent}\ \isavar{{\isasymGamma}}\ {\isacharparenleft}{\kern0pt}\isaconst{gset{\isacharunderscore}{\kern0pt}ops{\isachardot}{\kern0pt}sBall}\ \isavar{sMem}\ \isavar{sAll}\ \isavar{a}\ {\isacharparenleft}{\kern0pt}\isactrlbold {\isasymlambda}\isavar{sS}\ {\isacharparenleft}{\kern0pt}{\isacharparenleft}{\kern0pt}{\isasymupharpoonleft}\isavar{f}{\isacharparenright}{\kern0pt}\ \isactrlbold {\isasymcdot}\ \isactrlbold v\isactrlsub {\isadigit{0}}{\isacharparenright}{\kern0pt}{\isacharparenright}{\kern0pt}{\isacharparenright}{\kern0pt}{\isasymrbrakk}\ {\isasymLongrightarrow}\ \isavar{ent}\ \isavar{{\isasymGamma}}\ {\isacharparenleft}{\kern0pt}\isavar{sS}\ {\isacharparenleft}{\kern0pt}\isavar{sRep}\ \isavar{a}\ \isavar{f}{\isacharparenright}{\kern0pt}{\isacharparenright}{\kern0pt}}%
}%
\SNIP{Hybrids-Paper-Statements:thm:gs-rep-memD+2-0}{%
\isakeywordONE{thm}\isamarkupfalse%
\ gs{\isacharunderscore}{\kern0pt}rep{\isacharunderscore}{\kern0pt}memD%
\isanewline%
}%
\SNIP{Hybrids-Paper-Statements:thm:gs-rep-memD+2-1}{%
\isa{{\isasymlbrakk}\isaconst{gsetW{\isacharunderscore}{\kern0pt}rep}\ \isavar{sS}\ \isavar{sEq}\ \isavar{sMem}\ \isavar{sAll}\ \isavar{W}\ \isavar{HS}\ \isavar{ent}\ \isavar{sRep}{\isacharsemicolon}{\kern0pt}\ \isavar{ent}\ \isavar{{\isasymGamma}}\ {\isacharparenleft}{\kern0pt}\isavar{sS}\ \isavar{a}{\isacharparenright}{\kern0pt}{\isacharsemicolon}{\kern0pt}\ \isavar{ent}\ \isavar{{\isasymGamma}}\ {\isacharparenleft}{\kern0pt}\isaconst{gset{\isacharunderscore}{\kern0pt}ops{\isachardot}{\kern0pt}sBall}\ \isavar{sMem}\ \isavar{sAll}\ \isavar{a}\ {\isacharparenleft}{\kern0pt}\isactrlbold {\isasymlambda}\isavar{sS}\ {\isacharparenleft}{\kern0pt}{\isacharparenleft}{\kern0pt}{\isasymupharpoonleft}\isavar{f}{\isacharparenright}{\kern0pt}\ \isactrlbold {\isasymcdot}\ \isactrlbold v\isactrlsub {\isadigit{0}}{\isacharparenright}{\kern0pt}{\isacharparenright}{\kern0pt}{\isacharparenright}{\kern0pt}{\isacharsemicolon}{\kern0pt}\ \isavar{ent}\ \isavar{{\isasymGamma}}\ {\isacharparenleft}{\kern0pt}\isavar{sMem}\ \isavar{y}\ {\isacharparenleft}{\kern0pt}\isavar{sRep}\ \isavar{a}\ \isavar{f}{\isacharparenright}{\kern0pt}{\isacharparenright}{\kern0pt}{\isasymrbrakk}\ {\isasymLongrightarrow}\ \isavar{ent}\ \isavar{{\isasymGamma}}\ {\isacharparenleft}{\kern0pt}\isaconst{gset{\isacharunderscore}{\kern0pt}ops{\isachardot}{\kern0pt}sBex}\ \isavar{sMem}\ \isavar{sAll}\ \isavar{a}\ {\isacharparenleft}{\kern0pt}\isactrlbold {\isasymlambda}\isavar{sEq}\ {\isacharparenleft}{\kern0pt}{\isasymupharpoonleft}\isavar{y}{\isacharparenright}{\kern0pt}\ {\isacharparenleft}{\kern0pt}{\isacharparenleft}{\kern0pt}{\isasymupharpoonleft}\isavar{f}{\isacharparenright}{\kern0pt}\ \isactrlbold {\isasymcdot}\ \isactrlbold v\isactrlsub {\isadigit{0}}{\isacharparenright}{\kern0pt}{\isacharparenright}{\kern0pt}{\isacharparenright}{\kern0pt}}%
}%
\SNIP{Hybrids-Paper-Statements:thm:gs-rep-memI+2-0}{%
\isakeywordONE{thm}\isamarkupfalse%
\ gs{\isacharunderscore}{\kern0pt}rep{\isacharunderscore}{\kern0pt}memI%
\isanewline%
}%
\SNIP{Hybrids-Paper-Statements:thm:gs-rep-memI+2-1}{%
\isa{{\isasymlbrakk}\isaconst{gsetW{\isacharunderscore}{\kern0pt}rep}\ \isavar{sS}\ \isavar{sEq}\ \isavar{sMem}\ \isavar{sAll}\ \isavar{W}\ \isavar{HS}\ \isavar{ent}\ \isavar{sRep}{\isacharsemicolon}{\kern0pt}\ \isavar{ent}\ \isavar{{\isasymGamma}}\ {\isacharparenleft}{\kern0pt}\isavar{sS}\ \isavar{a}{\isacharparenright}{\kern0pt}{\isacharsemicolon}{\kern0pt}\ \isavar{ent}\ \isavar{{\isasymGamma}}\ {\isacharparenleft}{\kern0pt}\isaconst{gset{\isacharunderscore}{\kern0pt}ops{\isachardot}{\kern0pt}sBall}\ \isavar{sMem}\ \isavar{sAll}\ \isavar{a}\ {\isacharparenleft}{\kern0pt}\isactrlbold {\isasymlambda}\isavar{sS}\ {\isacharparenleft}{\kern0pt}{\isacharparenleft}{\kern0pt}{\isasymupharpoonleft}\isavar{f}{\isacharparenright}{\kern0pt}\ \isactrlbold {\isasymcdot}\ \isactrlbold v\isactrlsub {\isadigit{0}}{\isacharparenright}{\kern0pt}{\isacharparenright}{\kern0pt}{\isacharparenright}{\kern0pt}{\isacharsemicolon}{\kern0pt}\ \isavar{ent}\ \isavar{{\isasymGamma}}\ {\isacharparenleft}{\kern0pt}\isavar{sMem}\ \isavar{x}\ \isavar{a}{\isacharparenright}{\kern0pt}{\isasymrbrakk}\ {\isasymLongrightarrow}\ \isavar{ent}\ \isavar{{\isasymGamma}}\ {\isacharparenleft}{\kern0pt}\isavar{sMem}\ {\isacharparenleft}{\kern0pt}\isavar{f}\ \isactrlbold {\isasymcdot}\ \isavar{x}{\isacharparenright}{\kern0pt}\ {\isacharparenleft}{\kern0pt}\isavar{sRep}\ \isavar{a}\ \isavar{f}{\isacharparenright}{\kern0pt}{\isacharparenright}{\kern0pt}}%
}%
\SNIP{Hybrids-Paper-Statements:context:gset-rep+1-0}{%
\isakeywordONE{context}\isamarkupfalse%
\ gset{\isacharunderscore}{\kern0pt}rep%
}%
\SNIP{Hybrids-Paper-Statements:thm:gs-rep-S+3-0}{%
\isakeywordONE{thm}\isamarkupfalse%
\ gs{\isacharunderscore}{\kern0pt}rep{\isacharunderscore}{\kern0pt}S%
\isanewline%
}%
\SNIP{Hybrids-Paper-Statements:thm:gs-rep-S+3-1}{%
\isa{{\isasymlbrakk}\isaconst{gset{\isacharunderscore}{\kern0pt}rep}\ \isavar{sS}\ \isavar{sEq}\ \isavar{sMem}\ \isavar{sAll}\ \isavar{ent}\ \isavar{sRep}{\isacharsemicolon}{\kern0pt}\ \isavar{ent}\ \isavar{{\isasymGamma}}\ {\isacharparenleft}{\kern0pt}\isavar{sS}\ \isavar{a}{\isacharparenright}{\kern0pt}{\isacharsemicolon}{\kern0pt}\ \isavar{ent}\ \isavar{{\isasymGamma}}\ {\isacharparenleft}{\kern0pt}\isaconst{gset{\isacharunderscore}{\kern0pt}ops{\isachardot}{\kern0pt}sBall}\ \isavar{sMem}\ \isavar{sAll}\ \isavar{a}\ {\isacharparenleft}{\kern0pt}\isactrlbold {\isasymlambda}\isavar{sS}\ {\isacharparenleft}{\kern0pt}{\isacharparenleft}{\kern0pt}{\isasymupharpoonleft}\isavar{f}{\isacharparenright}{\kern0pt}\ \isactrlbold {\isasymcdot}\ \isactrlbold v\isactrlsub {\isadigit{0}}{\isacharparenright}{\kern0pt}{\isacharparenright}{\kern0pt}{\isacharparenright}{\kern0pt}{\isasymrbrakk}\ {\isasymLongrightarrow}\ \isavar{ent}\ \isavar{{\isasymGamma}}\ {\isacharparenleft}{\kern0pt}\isavar{sS}\ {\isacharparenleft}{\kern0pt}\isavar{sRep}\ \isavar{a}\ \isavar{f}{\isacharparenright}{\kern0pt}{\isacharparenright}{\kern0pt}}%
}%
\SNIP{Hybrids-Paper-Statements:thm:gs-rep-memD+3-0}{%
\isakeywordONE{thm}\isamarkupfalse%
\ gs{\isacharunderscore}{\kern0pt}rep{\isacharunderscore}{\kern0pt}memD%
\isanewline%
}%
\SNIP{Hybrids-Paper-Statements:thm:gs-rep-memD+3-1}{%
\isa{{\isasymlbrakk}\isaconst{gset{\isacharunderscore}{\kern0pt}rep}\ \isavar{sS}\ \isavar{sEq}\ \isavar{sMem}\ \isavar{sAll}\ \isavar{ent}\ \isavar{sRep}{\isacharsemicolon}{\kern0pt}\ \isavar{ent}\ \isavar{{\isasymGamma}}\ {\isacharparenleft}{\kern0pt}\isavar{sS}\ \isavar{a}{\isacharparenright}{\kern0pt}{\isacharsemicolon}{\kern0pt}\ \isavar{ent}\ \isavar{{\isasymGamma}}\ {\isacharparenleft}{\kern0pt}\isaconst{gset{\isacharunderscore}{\kern0pt}ops{\isachardot}{\kern0pt}sBall}\ \isavar{sMem}\ \isavar{sAll}\ \isavar{a}\ {\isacharparenleft}{\kern0pt}\isactrlbold {\isasymlambda}\isavar{sS}\ {\isacharparenleft}{\kern0pt}{\isacharparenleft}{\kern0pt}{\isasymupharpoonleft}\isavar{f}{\isacharparenright}{\kern0pt}\ \isactrlbold {\isasymcdot}\ \isactrlbold v\isactrlsub {\isadigit{0}}{\isacharparenright}{\kern0pt}{\isacharparenright}{\kern0pt}{\isacharparenright}{\kern0pt}{\isacharsemicolon}{\kern0pt}\ \isavar{ent}\ \isavar{{\isasymGamma}}\ {\isacharparenleft}{\kern0pt}\isavar{sMem}\ \isavar{y}\ {\isacharparenleft}{\kern0pt}\isavar{sRep}\ \isavar{a}\ \isavar{f}{\isacharparenright}{\kern0pt}{\isacharparenright}{\kern0pt}{\isasymrbrakk}\ {\isasymLongrightarrow}\ \isavar{ent}\ \isavar{{\isasymGamma}}\ {\isacharparenleft}{\kern0pt}\isaconst{gset{\isacharunderscore}{\kern0pt}ops{\isachardot}{\kern0pt}sBex}\ \isavar{sMem}\ \isavar{sAll}\ \isavar{a}\ {\isacharparenleft}{\kern0pt}\isactrlbold {\isasymlambda}\isavar{sEq}\ {\isacharparenleft}{\kern0pt}{\isasymupharpoonleft}\isavar{y}{\isacharparenright}{\kern0pt}\ {\isacharparenleft}{\kern0pt}{\isacharparenleft}{\kern0pt}{\isasymupharpoonleft}\isavar{f}{\isacharparenright}{\kern0pt}\ \isactrlbold {\isasymcdot}\ \isactrlbold v\isactrlsub {\isadigit{0}}{\isacharparenright}{\kern0pt}{\isacharparenright}{\kern0pt}{\isacharparenright}{\kern0pt}}%
}%
\SNIP{Hybrids-Paper-Statements:thm:gs-rep-memI+3-0}{%
\isakeywordONE{thm}\isamarkupfalse%
\ gs{\isacharunderscore}{\kern0pt}rep{\isacharunderscore}{\kern0pt}memI%
\isanewline%
}%
\SNIP{Hybrids-Paper-Statements:thm:gs-rep-memI+3-1}{%
\isa{{\isasymlbrakk}\isaconst{gset{\isacharunderscore}{\kern0pt}rep}\ \isavar{sS}\ \isavar{sEq}\ \isavar{sMem}\ \isavar{sAll}\ \isavar{ent}\ \isavar{sRep}{\isacharsemicolon}{\kern0pt}\ \isavar{ent}\ \isavar{{\isasymGamma}}\ {\isacharparenleft}{\kern0pt}\isavar{sS}\ \isavar{a}{\isacharparenright}{\kern0pt}{\isacharsemicolon}{\kern0pt}\ \isavar{ent}\ \isavar{{\isasymGamma}}\ {\isacharparenleft}{\kern0pt}\isaconst{gset{\isacharunderscore}{\kern0pt}ops{\isachardot}{\kern0pt}sBall}\ \isavar{sMem}\ \isavar{sAll}\ \isavar{a}\ {\isacharparenleft}{\kern0pt}\isactrlbold {\isasymlambda}\isavar{sS}\ {\isacharparenleft}{\kern0pt}{\isacharparenleft}{\kern0pt}{\isasymupharpoonleft}\isavar{f}{\isacharparenright}{\kern0pt}\ \isactrlbold {\isasymcdot}\ \isactrlbold v\isactrlsub {\isadigit{0}}{\isacharparenright}{\kern0pt}{\isacharparenright}{\kern0pt}{\isacharparenright}{\kern0pt}{\isacharsemicolon}{\kern0pt}\ \isavar{ent}\ \isavar{{\isasymGamma}}\ {\isacharparenleft}{\kern0pt}\isavar{sMem}\ \isavar{x}\ \isavar{a}{\isacharparenright}{\kern0pt}{\isasymrbrakk}\ {\isasymLongrightarrow}\ \isavar{ent}\ \isavar{{\isasymGamma}}\ {\isacharparenleft}{\kern0pt}\isavar{sMem}\ {\isacharparenleft}{\kern0pt}\isavar{f}\ \isactrlbold {\isasymcdot}\ \isavar{x}{\isacharparenright}{\kern0pt}\ {\isacharparenleft}{\kern0pt}\isavar{sRep}\ \isavar{a}\ \isavar{f}{\isacharparenright}{\kern0pt}{\isacharparenright}{\kern0pt}}%
}%
\SNIP{Hybrids-Paper-Statements:context:gsetW-sati+1-0}{%
\isakeywordONE{context}\isamarkupfalse%
\ gsetW{\isacharunderscore}{\kern0pt}sati%
}%
\SNIP{Hybrids-Paper-Statements:thm:gs-sati+2-0}{%
\isakeywordONE{thm}\isamarkupfalse%
\ gs{\isacharunderscore}{\kern0pt}sati%
\isanewline%
}%
\SNIP{Hybrids-Paper-Statements:thm:gs-sati+2-1}{%
\isa{{\isasymlbrakk}\isaconst{gsetW{\isacharunderscore}{\kern0pt}sati}\ \isavar{sS}\ \isavar{sEq}\ \isavar{sMem}\ \isavar{sAll}\ \isavar{W}\ \isavar{HS}\ \isavar{ent}{\isacharsemicolon}{\kern0pt}\ \isavar{ent}\ \isavar{{\isasymGamma}}\ {\isacharparenleft}{\kern0pt}\isavar{sAll}\ {\isacharparenleft}{\kern0pt}\isactrlbold {\isasymlambda}{\isacharparenleft}{\kern0pt}{\isacharparenleft}{\kern0pt}{\isasymupharpoonleft}\isavar{f}{\isacharparenright}{\kern0pt}\ \isactrlbold {\isasymcdot}\ \isactrlbold v\isactrlsub {\isadigit{0}}\ \isactrlbold B{\isacharparenright}{\kern0pt}{\isacharparenright}{\kern0pt}{\isacharparenright}{\kern0pt}{\isasymrbrakk}\ {\isasymLongrightarrow}\ \isavar{ent}\ \isavar{{\isasymGamma}}\ {\isacharparenleft}{\kern0pt}\isavar{sAll}\ \isavar{f}\ \isactrlbold B{\isacharparenright}{\kern0pt}}%
}%
\SNIP{Hybrids-Paper-Statements:thm:gz-dec-ms+2-0}{%
\isakeywordONE{thm}\isamarkupfalse%
\ gz{\isacharunderscore}{\kern0pt}dec{\isacharunderscore}{\kern0pt}ms%
\isanewline%
}%
\SNIP{Hybrids-Paper-Statements:thm:gz-dec-ms+2-1}{%
\isa{{\isasymlbrakk}\isaconst{gsetW{\isacharunderscore}{\kern0pt}sati}\ \isavar{sS}\ \isavar{sEq}\ \isavar{sMem}\ \isavar{sAll}\ \isavar{W}\ \isavar{HS}\ \isavar{ent}{\isacharsemicolon}{\kern0pt}\ \isaconst{gset{\isacharunderscore}{\kern0pt}ops{\isachardot}{\kern0pt}pure{\isacharunderscore}{\kern0pt}fm}\ \isavar{sEq}\ \isavar{sMem}\ \isavar{sAll}\ {\isacharparenleft}{\kern0pt}\isaconst{length}\ \isavar{ts}\ {\isacharplus}{\kern0pt}\ \isavar{k}{\isacharparenright}{\kern0pt}\ \isavar{{\isasymphi}}{\isacharsemicolon}{\kern0pt}\ \isaconst{wfcW}\ \isavar{W}\ \isavar{{\isasymDelta}}{\isacharsemicolon}{\kern0pt}\ {\isasymAnd}\isabound{t}{\isachardot}{\kern0pt}\ \isabound{t}\ {\isasymin}\ \isaconst{set}\ \isavar{ts}\ {\isasymLongrightarrow}\ \isavar{ent}\ \isavar{{\isasymDelta}}\ {\isacharparenleft}{\kern0pt}\isavar{sS}\ \isabound{t}{\isacharparenright}{\kern0pt}{\isacharsemicolon}{\kern0pt}\ {\isasymAnd}\isabound{i}{\isachardot}{\kern0pt}\ \isabound{i}\ {\isacharless}{\kern0pt}\ \isavar{k}\ {\isasymLongrightarrow}\ \isavar{ent}\ \isavar{{\isasymDelta}}\ {\isacharparenleft}{\kern0pt}\isavar{sS}\ {\isacharparenleft}{\kern0pt}\isaconst{trmVar}\ \isabound{i}{\isacharparenright}{\kern0pt}{\isacharparenright}{\kern0pt}{\isasymrbrakk}\ {\isasymLongrightarrow}\ \isavar{ent}\ \isavar{{\isasymDelta}}\ {\isacharparenleft}{\kern0pt}\isaconst{gzms}\ \isavar{ts}\ {\isasymdownharpoonleft}\ \isavar{{\isasymphi}}\ \isactrlbold B{\isacharparenright}{\kern0pt}}%
}%
\SNIP{Hybrids-Paper-Statements:context:gset-sati+1-0}{%
\isakeywordONE{context}\isamarkupfalse%
\ gset{\isacharunderscore}{\kern0pt}sati%
}%
\SNIP{Hybrids-Paper-Statements:thm:gs-sati+3-0}{%
\isakeywordONE{thm}\isamarkupfalse%
\ gs{\isacharunderscore}{\kern0pt}sati%
\isanewline%
}%
\SNIP{Hybrids-Paper-Statements:thm:gs-sati+3-1}{%
\isa{{\isasymlbrakk}\isaconst{gset{\isacharunderscore}{\kern0pt}sati}\ \isavar{sS}\ \isavar{sEq}\ \isavar{sMem}\ \isavar{sAll}\ \isavar{ent}{\isacharsemicolon}{\kern0pt}\ \isavar{ent}\ \isavar{{\isasymGamma}}\ {\isacharparenleft}{\kern0pt}\isavar{sAll}\ {\isacharparenleft}{\kern0pt}\isactrlbold {\isasymlambda}{\isacharparenleft}{\kern0pt}{\isacharparenleft}{\kern0pt}{\isasymupharpoonleft}\isavar{f}{\isacharparenright}{\kern0pt}\ \isactrlbold {\isasymcdot}\ \isactrlbold v\isactrlsub {\isadigit{0}}\ \isactrlbold B{\isacharparenright}{\kern0pt}{\isacharparenright}{\kern0pt}{\isacharparenright}{\kern0pt}{\isasymrbrakk}\ {\isasymLongrightarrow}\ \isavar{ent}\ \isavar{{\isasymGamma}}\ {\isacharparenleft}{\kern0pt}\isavar{sAll}\ \isavar{f}\ \isactrlbold B{\isacharparenright}{\kern0pt}}%
}%
\SNIP{Hybrids-Paper-Statements:thm:gz-dec-ms+3-0}{%
\isakeywordONE{thm}\isamarkupfalse%
\ gz{\isacharunderscore}{\kern0pt}dec{\isacharunderscore}{\kern0pt}ms%
\isanewline%
}%
\SNIP{Hybrids-Paper-Statements:thm:gz-dec-ms+3-1}{%
\isa{{\isasymlbrakk}\isaconst{gset{\isacharunderscore}{\kern0pt}sati}\ \isavar{sS}\ \isavar{sEq}\ \isavar{sMem}\ \isavar{sAll}\ \isavar{ent}{\isacharsemicolon}{\kern0pt}\ \isaconst{gset{\isacharunderscore}{\kern0pt}ops{\isachardot}{\kern0pt}pure{\isacharunderscore}{\kern0pt}fm}\ \isavar{sEq}\ \isavar{sMem}\ \isavar{sAll}\ {\isacharparenleft}{\kern0pt}\isaconst{length}\ \isavar{ts}\ {\isacharplus}{\kern0pt}\ \isavar{k}{\isacharparenright}{\kern0pt}\ \isavar{{\isasymphi}}{\isacharsemicolon}{\kern0pt}\ \isaconst{wfc}\ \isavar{{\isasymDelta}}{\isacharsemicolon}{\kern0pt}\ {\isasymAnd}\isabound{t}{\isachardot}{\kern0pt}\ \isabound{t}\ {\isasymin}\ \isaconst{set}\ \isavar{ts}\ {\isasymLongrightarrow}\ \isavar{ent}\ \isavar{{\isasymDelta}}\ {\isacharparenleft}{\kern0pt}\isavar{sS}\ \isabound{t}{\isacharparenright}{\kern0pt}{\isacharsemicolon}{\kern0pt}\ {\isasymAnd}\isabound{i}{\isachardot}{\kern0pt}\ \isabound{i}\ {\isacharless}{\kern0pt}\ \isavar{k}\ {\isasymLongrightarrow}\ \isavar{ent}\ \isavar{{\isasymDelta}}\ {\isacharparenleft}{\kern0pt}\isavar{sS}\ {\isacharparenleft}{\kern0pt}\isaconst{trmVar}\ \isabound{i}{\isacharparenright}{\kern0pt}{\isacharparenright}{\kern0pt}{\isasymrbrakk}\ {\isasymLongrightarrow}\ \isavar{ent}\ \isavar{{\isasymDelta}}\ {\isacharparenleft}{\kern0pt}\isaconst{gzms}\ \isavar{ts}\ {\isasymdownharpoonleft}\ \isavar{{\isasymphi}}\ \isactrlbold B{\isacharparenright}{\kern0pt}}%
}%
\SNIP{Hybrids-Paper-Statements:context:gset-sep+1-0}{%
\isakeywordONE{context}\isamarkupfalse%
\ gset{\isacharunderscore}{\kern0pt}sep%
}%
\SNIP{Hybrids-Paper-Statements:thm:gs-sep-S+3-0}{%
\isakeywordONE{thm}\isamarkupfalse%
\ gs{\isacharunderscore}{\kern0pt}sep{\isacharunderscore}{\kern0pt}S%
\isanewline%
}%
\SNIP{Hybrids-Paper-Statements:thm:gs-sep-S+3-1}{%
\isa{{\isasymlbrakk}\isaconst{gset{\isacharunderscore}{\kern0pt}sep}\ \isavar{sS}\ \isavar{sEq}\ \isavar{sMem}\ \isavar{sAll}\ \isavar{ent}\ \isavar{sSep}{\isacharsemicolon}{\kern0pt}\ \isavar{ent}\ \isavar{{\isasymGamma}}\ {\isacharparenleft}{\kern0pt}\isavar{sS}\ \isavar{a}{\isacharparenright}{\kern0pt}{\isacharsemicolon}{\kern0pt}\ \isavar{ent}\ \isavar{{\isasymGamma}}\ {\isacharparenleft}{\kern0pt}\isaconst{gset{\isacharunderscore}{\kern0pt}ops{\isachardot}{\kern0pt}sBall}\ \isavar{sMem}\ \isavar{sAll}\ \isavar{a}\ {\isacharparenleft}{\kern0pt}\isactrlbold {\isasymlambda}{\isacharparenleft}{\kern0pt}{\isacharparenleft}{\kern0pt}{\isasymupharpoonleft}\isavar{f}{\isacharparenright}{\kern0pt}\ \isactrlbold {\isasymcdot}\ \isactrlbold v\isactrlsub {\isadigit{0}}\ \isactrlbold B{\isacharparenright}{\kern0pt}{\isacharparenright}{\kern0pt}{\isacharparenright}{\kern0pt}{\isasymrbrakk}\ {\isasymLongrightarrow}\ \isavar{ent}\ \isavar{{\isasymGamma}}\ {\isacharparenleft}{\kern0pt}\isavar{sS}\ {\isacharparenleft}{\kern0pt}\isavar{sSep}\ \isavar{a}\ \isavar{f}{\isacharparenright}{\kern0pt}{\isacharparenright}{\kern0pt}}%
}%
\SNIP{Hybrids-Paper-Statements:context:gsetW-ext-bati+1-0}{%
\isakeywordONE{context}\isamarkupfalse%
\ gsetW{\isacharunderscore}{\kern0pt}ext{\isacharunderscore}{\kern0pt}bati%
}%
\SNIP{Hybrids-Paper-Statements:thm:gs-zf-ext-bati+2-0}{%
\isakeywordONE{thm}\isamarkupfalse%
\ gs{\isacharunderscore}{\kern0pt}zf{\isacharunderscore}{\kern0pt}ext{\isacharunderscore}{\kern0pt}bati%
\isanewline%
}%
\SNIP{Hybrids-Paper-Statements:thm:gs-zf-ext-bati+2-1}{%
\isa{\isaconst{gsetW{\isacharunderscore}{\kern0pt}ext{\isacharunderscore}{\kern0pt}bati}\ \isavar{sS}\ \isavar{sEq}\ \isavar{sMem}\ \isavar{sAll}\ \isavar{W}\ \isavar{HS}\ \isavar{ent}\ {\isasymLongrightarrow}\ \isavar{ent}\ \isavar{{\isasymGamma}}\ {\isacharparenleft}{\kern0pt}\isavar{sAll}\ {\isacharparenleft}{\kern0pt}\isactrlbold {\isasymlambda}\isavar{sAll}\ {\isacharparenleft}{\kern0pt}\isactrlbold {\isasymlambda}{\isacharparenleft}{\kern0pt}\isavar{sAll}\ {\isacharparenleft}{\kern0pt}\isactrlbold {\isasymlambda}{\isacharparenleft}{\kern0pt}\isavar{sMem}\ \isactrlbold v\isactrlsub {\isadigit{0}}\ {\isacharparenleft}{\kern0pt}\isaconst{trmVar}\ {\isadigit{2}}{\isacharparenright}{\kern0pt}\ \isactrlbold {\isasymlongleftrightarrow}\ \isavar{sMem}\ \isactrlbold v\isactrlsub {\isadigit{0}}\ {\isacharparenleft}{\kern0pt}\isaconst{trmVar}\ {\isadigit{1}}{\isacharparenright}{\kern0pt}{\isacharparenright}{\kern0pt}{\isacharparenright}{\kern0pt}\ \isactrlbold {\isasymlongrightarrow}\ \isavar{sEq}\ {\isacharparenleft}{\kern0pt}\isaconst{trmVar}\ {\isadigit{1}}{\isacharparenright}{\kern0pt}\ \isactrlbold v\isactrlsub {\isadigit{0}}{\isacharparenright}{\kern0pt}{\isacharparenright}{\kern0pt}{\isacharparenright}{\kern0pt}{\isacharparenright}{\kern0pt}}%
}%
\SNIP{Hybrids-Paper-Statements:context:gset-ext-bati+1-0}{%
\isakeywordONE{context}\isamarkupfalse%
\ gset{\isacharunderscore}{\kern0pt}ext{\isacharunderscore}{\kern0pt}bati%
}%
\SNIP{Hybrids-Paper-Statements:thm:gs-zf-ext-bati+3-0}{%
\isakeywordONE{thm}\isamarkupfalse%
\ gs{\isacharunderscore}{\kern0pt}zf{\isacharunderscore}{\kern0pt}ext{\isacharunderscore}{\kern0pt}bati%
\isanewline%
}%
\SNIP{Hybrids-Paper-Statements:thm:gs-zf-ext-bati+3-1}{%
\isa{\isaconst{gset{\isacharunderscore}{\kern0pt}ext{\isacharunderscore}{\kern0pt}bati}\ \isavar{sS}\ \isavar{sEq}\ \isavar{sMem}\ \isavar{sAll}\ \isavar{ent}\ {\isasymLongrightarrow}\ \isavar{ent}\ \isavar{{\isasymGamma}}\ {\isacharparenleft}{\kern0pt}\isavar{sAll}\ {\isacharparenleft}{\kern0pt}\isactrlbold {\isasymlambda}\isavar{sAll}\ {\isacharparenleft}{\kern0pt}\isactrlbold {\isasymlambda}{\isacharparenleft}{\kern0pt}\isavar{sAll}\ {\isacharparenleft}{\kern0pt}\isactrlbold {\isasymlambda}{\isacharparenleft}{\kern0pt}\isavar{sMem}\ \isactrlbold v\isactrlsub {\isadigit{0}}\ {\isacharparenleft}{\kern0pt}\isaconst{trmVar}\ {\isadigit{2}}{\isacharparenright}{\kern0pt}\ \isactrlbold {\isasymlongleftrightarrow}\ \isavar{sMem}\ \isactrlbold v\isactrlsub {\isadigit{0}}\ {\isacharparenleft}{\kern0pt}\isaconst{trmVar}\ {\isadigit{1}}{\isacharparenright}{\kern0pt}{\isacharparenright}{\kern0pt}{\isacharparenright}{\kern0pt}\ \isactrlbold {\isasymlongrightarrow}\ \isavar{sEq}\ {\isacharparenleft}{\kern0pt}\isaconst{trmVar}\ {\isadigit{1}}{\isacharparenright}{\kern0pt}\ \isactrlbold v\isactrlsub {\isadigit{0}}{\isacharparenright}{\kern0pt}{\isacharparenright}{\kern0pt}{\isacharparenright}{\kern0pt}{\isacharparenright}{\kern0pt}}%
}%
\SNIP{Hybrids-Paper-Statements:context:gzf-hf+1-0}{%
\isakeywordONE{context}\isamarkupfalse%
\ gzf{\isacharunderscore}{\kern0pt}hf%
}%
\SNIP{Hybrids-Paper-Statements:thm:gz-allB+3-0}{%
\isakeywordONE{thm}\isamarkupfalse%
\ gz{\isacharunderscore}{\kern0pt}allB%
\isanewline%
}%
\SNIP{Hybrids-Paper-Statements:thm:gz-allB+3-1}{%
\isa{{\isasymlbrakk}\isaconst{gzf{\isacharunderscore}{\kern0pt}hf}\ \isavar{sS}\ \isavar{sEq}\ \isavar{sMem}\ \isavar{sAll}\ \isavar{ent}\ \isavar{sEmp}\ \isavar{sPair}\ \isavar{sUni}\ \isavar{sPow}\ \isavar{sSep}\ \isavar{sRep}\ \isavar{sCh}{\isacharsemicolon}{\kern0pt}\ \isaconst{wfc}\ \isavar{{\isasymDelta}}{\isacharsemicolon}{\kern0pt}\ \isaconst{wft}\ \isavar{b}{\isacharsemicolon}{\kern0pt}\ {\isasymAnd}\isabound{{\isasymDelta}{\isacharprime}{\kern0pt}}\ \isabound{y}{\isachardot}{\kern0pt}\ {\isasymlbrakk}\isaconst{wfc}\ \isabound{{\isasymDelta}{\isacharprime}{\kern0pt}}{\isacharsemicolon}{\kern0pt}\ {\isasymAnd}\isabound{{\isasymphi}}{\isachardot}{\kern0pt}\ \isavar{ent}\ \isavar{{\isasymDelta}}\ \isabound{{\isasymphi}}\ {\isasymLongrightarrow}\ \isavar{ent}\ \isabound{{\isasymDelta}{\isacharprime}{\kern0pt}}\ \isabound{{\isasymphi}}{\isacharsemicolon}{\kern0pt}\ \isavar{ent}\ \isabound{{\isasymDelta}{\isacharprime}{\kern0pt}}\ {\isacharparenleft}{\kern0pt}\isavar{sS}\ \isabound{y}{\isacharparenright}{\kern0pt}{\isasymrbrakk}\ {\isasymLongrightarrow}\ \isavar{ent}\ \isabound{{\isasymDelta}{\isacharprime}{\kern0pt}}\ {\isacharparenleft}{\kern0pt}\isaconst{gzms}\ {\isacharbrackleft}{\kern0pt}\isabound{y}{\isacharbrackright}{\kern0pt}\ {\isasymdownharpoonleft}\ \isavar{b}\ \isactrlbold B{\isacharparenright}{\kern0pt}{\isasymrbrakk}\ {\isasymLongrightarrow}\ \isavar{ent}\ \isavar{{\isasymDelta}}\ {\isacharparenleft}{\kern0pt}\isavar{sAll}\ {\isacharparenleft}{\kern0pt}\isactrlbold {\isasymlambda}{\isacharparenleft}{\kern0pt}{\isacharparenleft}{\kern0pt}{\isasymupharpoonleft}{\isacharparenleft}{\kern0pt}\isactrlbold {\isasymlambda}\isavar{b}{\isacharparenright}{\kern0pt}{\isacharparenright}{\kern0pt}\ \isactrlbold {\isasymcdot}\ \isactrlbold v\isactrlsub {\isadigit{0}}\ \isactrlbold B{\isacharparenright}{\kern0pt}{\isacharparenright}{\kern0pt}{\isacharparenright}{\kern0pt}}%
}%
\SNIP{Hybrids-Paper-Statements:thm:gz-ballB+3-0}{%
\isakeywordONE{thm}\isamarkupfalse%
\ gz{\isacharunderscore}{\kern0pt}ballB%
\isanewline%
}%
\SNIP{Hybrids-Paper-Statements:thm:gz-ballB+3-1}{%
\isa{{\isasymlbrakk}\isaconst{gzf{\isacharunderscore}{\kern0pt}hf}\ \isavar{sS}\ \isavar{sEq}\ \isavar{sMem}\ \isavar{sAll}\ \isavar{ent}\ \isavar{sEmp}\ \isavar{sPair}\ \isavar{sUni}\ \isavar{sPow}\ \isavar{sSep}\ \isavar{sRep}\ \isavar{sCh}{\isacharsemicolon}{\kern0pt}\ \isaconst{wfc}\ \isavar{{\isasymDelta}}{\isacharsemicolon}{\kern0pt}\ \isavar{ent}\ \isavar{{\isasymDelta}}\ {\isacharparenleft}{\kern0pt}\isavar{sS}\ \isavar{a}{\isacharparenright}{\kern0pt}{\isacharsemicolon}{\kern0pt}\ \isaconst{wft}\ \isavar{b}{\isacharsemicolon}{\kern0pt}\ {\isasymAnd}\isabound{{\isasymDelta}{\isacharprime}{\kern0pt}}\ \isabound{x}{\isachardot}{\kern0pt}\ {\isasymlbrakk}\isaconst{wfc}\ \isabound{{\isasymDelta}{\isacharprime}{\kern0pt}}{\isacharsemicolon}{\kern0pt}\ {\isasymAnd}\isabound{{\isasymphi}}{\isachardot}{\kern0pt}\ \isavar{ent}\ \isavar{{\isasymDelta}}\ \isabound{{\isasymphi}}\ {\isasymLongrightarrow}\ \isavar{ent}\ \isabound{{\isasymDelta}{\isacharprime}{\kern0pt}}\ \isabound{{\isasymphi}}{\isacharsemicolon}{\kern0pt}\ \isavar{ent}\ \isabound{{\isasymDelta}{\isacharprime}{\kern0pt}}\ {\isacharparenleft}{\kern0pt}\isavar{sS}\ \isabound{x}{\isacharparenright}{\kern0pt}{\isacharsemicolon}{\kern0pt}\ \isavar{ent}\ \isabound{{\isasymDelta}{\isacharprime}{\kern0pt}}\ {\isacharparenleft}{\kern0pt}\isavar{sMem}\ \isabound{x}\ \isavar{a}{\isacharparenright}{\kern0pt}{\isasymrbrakk}\ {\isasymLongrightarrow}\ \isavar{ent}\ \isabound{{\isasymDelta}{\isacharprime}{\kern0pt}}\ {\isacharparenleft}{\kern0pt}\isaconst{gzms}\ {\isacharbrackleft}{\kern0pt}\isabound{x}{\isacharbrackright}{\kern0pt}\ {\isasymdownharpoonleft}\ \isavar{b}\ \isactrlbold B{\isacharparenright}{\kern0pt}{\isasymrbrakk}\ {\isasymLongrightarrow}\ \isavar{ent}\ \isavar{{\isasymDelta}}\ {\isacharparenleft}{\kern0pt}\isaconst{gset{\isacharunderscore}{\kern0pt}ops{\isachardot}{\kern0pt}sBall}\ \isavar{sMem}\ \isavar{sAll}\ \isavar{a}\ {\isacharparenleft}{\kern0pt}\isactrlbold {\isasymlambda}{\isacharparenleft}{\kern0pt}{\isacharparenleft}{\kern0pt}{\isasymupharpoonleft}{\isacharparenleft}{\kern0pt}\isactrlbold {\isasymlambda}\isavar{b}{\isacharparenright}{\kern0pt}{\isacharparenright}{\kern0pt}\ \isactrlbold {\isasymcdot}\ \isactrlbold v\isactrlsub {\isadigit{0}}\ \isactrlbold B{\isacharparenright}{\kern0pt}{\isacharparenright}{\kern0pt}{\isacharparenright}{\kern0pt}}%
}%
\SNIP{Hybrids-Paper-Statements:thm:gz-rep-inst+3-0}{%
\isakeywordONE{thm}\isamarkupfalse%
\ gz{\isacharunderscore}{\kern0pt}rep{\isacharunderscore}{\kern0pt}inst%
\isanewline%
}%
\SNIP{Hybrids-Paper-Statements:thm:gz-rep-inst+3-1}{%
\isa{{\isasymlbrakk}\isaconst{gzf{\isacharunderscore}{\kern0pt}hf}\ \isavar{sS}\ \isavar{sEq}\ \isavar{sMem}\ \isavar{sAll}\ \isavar{ent}\ \isavar{sEmp}\ \isavar{sPair}\ \isavar{sUni}\ \isavar{sPow}\ \isavar{sSep}\ \isavar{sRep}\ \isavar{sCh}{\isacharsemicolon}{\kern0pt}\ \isaconst{wfc}\ \isavar{{\isasymGamma}}{\isacharsemicolon}{\kern0pt}\ \isaconst{gset{\isacharunderscore}{\kern0pt}ops{\isachardot}{\kern0pt}pure{\isacharunderscore}{\kern0pt}fm}\ \isavar{sEq}\ \isavar{sMem}\ \isavar{sAll}\ {\isacharparenleft}{\kern0pt}\isaconst{Suc}\ {\isacharparenleft}{\kern0pt}\isaconst{Suc}\ \isavar{k}{\isacharparenright}{\kern0pt}{\isacharparenright}{\kern0pt}\ \isavar{{\isasympsi}}{\isacharsemicolon}{\kern0pt}\ {\isasymAnd}\isabound{i}{\isachardot}{\kern0pt}\ \isabound{i}\ {\isacharless}{\kern0pt}\ \isavar{k}\ {\isasymLongrightarrow}\ \isavar{sS}\ {\isacharparenleft}{\kern0pt}\isaconst{trmVar}\ \isabound{i}{\isacharparenright}{\kern0pt}\ {\isacharbar}{\kern0pt}{\isasymin}{\isacharbar}{\kern0pt}\ \isavar{{\isasymGamma}}{\isasymrbrakk}\ {\isasymLongrightarrow}\ \isavar{ent}\ \isavar{{\isasymGamma}}\ {\isacharparenleft}{\kern0pt}\isaconst{gset{\isacharunderscore}{\kern0pt}ops{\isachardot}{\kern0pt}gz{\isacharunderscore}{\kern0pt}rep{\isacharunderscore}{\kern0pt}tau}\ \isavar{sEq}\ \isavar{sMem}\ \isavar{sAll}\ \isavar{{\isasympsi}}{\isacharparenright}{\kern0pt}}%
}%
\SNIP{Hybrids-Paper-Statements:thm:gz-sepD+3-0}{%
\isakeywordONE{thm}\isamarkupfalse%
\ gz{\isacharunderscore}{\kern0pt}sepD%
\isanewline%
}%
\SNIP{Hybrids-Paper-Statements:thm:gz-sepD+3-1}{%
\isa{{\isasymlbrakk}\isaconst{gzf{\isacharunderscore}{\kern0pt}hf}\ \isavar{sS}\ \isavar{sEq}\ \isavar{sMem}\ \isavar{sAll}\ \isavar{ent}\ \isavar{sEmp}\ \isavar{sPair}\ \isavar{sUni}\ \isavar{sPow}\ \isavar{sSep}\ \isavar{sRep}\ \isavar{sCh}{\isacharsemicolon}{\kern0pt}\ \isavar{ent}\ \isavar{{\isasymDelta}}\ {\isacharparenleft}{\kern0pt}\isavar{sS}\ \isavar{A}{\isacharparenright}{\kern0pt}{\isacharsemicolon}{\kern0pt}\ \isavar{ent}\ \isavar{{\isasymDelta}}\ {\isacharparenleft}{\kern0pt}\isaconst{gset{\isacharunderscore}{\kern0pt}ops{\isachardot}{\kern0pt}sBall}\ \isavar{sMem}\ \isavar{sAll}\ \isavar{A}\ {\isacharparenleft}{\kern0pt}\isactrlbold {\isasymlambda}{\isacharparenleft}{\kern0pt}{\isacharparenleft}{\kern0pt}{\isasymupharpoonleft}{\isacharparenleft}{\kern0pt}\isactrlbold {\isasymlambda}\isavar{b}{\isacharparenright}{\kern0pt}{\isacharparenright}{\kern0pt}\ \isactrlbold {\isasymcdot}\ \isactrlbold v\isactrlsub {\isadigit{0}}\ \isactrlbold B{\isacharparenright}{\kern0pt}{\isacharparenright}{\kern0pt}{\isacharparenright}{\kern0pt}{\isacharsemicolon}{\kern0pt}\ \isavar{ent}\ \isavar{{\isasymDelta}}\ {\isacharparenleft}{\kern0pt}\isavar{sMem}\ \isavar{x}\ {\isacharparenleft}{\kern0pt}\isavar{sSep}\ \isavar{A}\ {\isacharparenleft}{\kern0pt}\isactrlbold {\isasymlambda}\isavar{b}{\isacharparenright}{\kern0pt}{\isacharparenright}{\kern0pt}{\isacharparenright}{\kern0pt}{\isacharsemicolon}{\kern0pt}\ \isavar{ent}\ \isavar{{\isasymDelta}}\ {\isacharparenleft}{\kern0pt}\isavar{sS}\ \isavar{x}{\isacharparenright}{\kern0pt}{\isasymrbrakk}\ {\isasymLongrightarrow}\ \isavar{ent}\ \isavar{{\isasymDelta}}\ {\isacharparenleft}{\kern0pt}\isavar{sMem}\ \isavar{x}\ \isavar{A}{\isacharparenright}{\kern0pt}\isasep\isanewline%
}%
\SNIP{Hybrids-Paper-Statements:thm:gz-sepD+3-2}{%
{\isasymlbrakk}\isaconst{gzf{\isacharunderscore}{\kern0pt}hf}\ \isavar{sS}\ \isavar{sEq}\ \isavar{sMem}\ \isavar{sAll}\ \isavar{ent}\ \isavar{sEmp}\ \isavar{sPair}\ \isavar{sUni}\ \isavar{sPow}\ \isavar{sSep}\ \isavar{sRep}\ \isavar{sCh}{\isacharsemicolon}{\kern0pt}\ \isavar{ent}\ \isavar{{\isasymDelta}}\ {\isacharparenleft}{\kern0pt}\isavar{sS}\ \isavar{A}{\isacharparenright}{\kern0pt}{\isacharsemicolon}{\kern0pt}\ \isavar{ent}\ \isavar{{\isasymDelta}}\ {\isacharparenleft}{\kern0pt}\isaconst{gset{\isacharunderscore}{\kern0pt}ops{\isachardot}{\kern0pt}sBall}\ \isavar{sMem}\ \isavar{sAll}\ \isavar{A}\ {\isacharparenleft}{\kern0pt}\isactrlbold {\isasymlambda}{\isacharparenleft}{\kern0pt}{\isacharparenleft}{\kern0pt}{\isasymupharpoonleft}{\isacharparenleft}{\kern0pt}\isactrlbold {\isasymlambda}\isavar{b}{\isacharparenright}{\kern0pt}{\isacharparenright}{\kern0pt}\ \isactrlbold {\isasymcdot}\ \isactrlbold v\isactrlsub {\isadigit{0}}\ \isactrlbold B{\isacharparenright}{\kern0pt}{\isacharparenright}{\kern0pt}{\isacharparenright}{\kern0pt}{\isacharsemicolon}{\kern0pt}\ \isavar{ent}\ \isavar{{\isasymDelta}}\ {\isacharparenleft}{\kern0pt}\isavar{sMem}\ \isavar{x}\ {\isacharparenleft}{\kern0pt}\isavar{sSep}\ \isavar{A}\ {\isacharparenleft}{\kern0pt}\isactrlbold {\isasymlambda}\isavar{b}{\isacharparenright}{\kern0pt}{\isacharparenright}{\kern0pt}{\isacharparenright}{\kern0pt}{\isacharsemicolon}{\kern0pt}\ \isavar{ent}\ \isavar{{\isasymDelta}}\ {\isacharparenleft}{\kern0pt}\isavar{sS}\ \isavar{x}{\isacharparenright}{\kern0pt}{\isasymrbrakk}\ {\isasymLongrightarrow}\ \isavar{ent}\ \isavar{{\isasymDelta}}\ {\isacharparenleft}{\kern0pt}\isaconst{gzms}\ {\isacharbrackleft}{\kern0pt}\isavar{x}{\isacharbrackright}{\kern0pt}\ {\isasymdownharpoonleft}\ \isavar{b}{\isacharparenright}{\kern0pt}}%
}%
\SNIP{Hybrids-Paper-Statements:thm:gz-sepI+3-0}{%
\isakeywordONE{thm}\isamarkupfalse%
\ gz{\isacharunderscore}{\kern0pt}sepI%
\isanewline%
}%
\SNIP{Hybrids-Paper-Statements:thm:gz-sepI+3-1}{%
\isa{{\isasymlbrakk}\isaconst{gzf{\isacharunderscore}{\kern0pt}hf}\ \isavar{sS}\ \isavar{sEq}\ \isavar{sMem}\ \isavar{sAll}\ \isavar{ent}\ \isavar{sEmp}\ \isavar{sPair}\ \isavar{sUni}\ \isavar{sPow}\ \isavar{sSep}\ \isavar{sRep}\ \isavar{sCh}{\isacharsemicolon}{\kern0pt}\ \isavar{ent}\ \isavar{{\isasymDelta}}\ {\isacharparenleft}{\kern0pt}\isavar{sS}\ \isavar{A}{\isacharparenright}{\kern0pt}{\isacharsemicolon}{\kern0pt}\ \isavar{ent}\ \isavar{{\isasymDelta}}\ {\isacharparenleft}{\kern0pt}\isaconst{gset{\isacharunderscore}{\kern0pt}ops{\isachardot}{\kern0pt}sBall}\ \isavar{sMem}\ \isavar{sAll}\ \isavar{A}\ {\isacharparenleft}{\kern0pt}\isactrlbold {\isasymlambda}{\isacharparenleft}{\kern0pt}{\isacharparenleft}{\kern0pt}{\isasymupharpoonleft}{\isacharparenleft}{\kern0pt}\isactrlbold {\isasymlambda}\isavar{b}{\isacharparenright}{\kern0pt}{\isacharparenright}{\kern0pt}\ \isactrlbold {\isasymcdot}\ \isactrlbold v\isactrlsub {\isadigit{0}}\ \isactrlbold B{\isacharparenright}{\kern0pt}{\isacharparenright}{\kern0pt}{\isacharparenright}{\kern0pt}{\isacharsemicolon}{\kern0pt}\ \isavar{ent}\ \isavar{{\isasymDelta}}\ {\isacharparenleft}{\kern0pt}\isavar{sMem}\ \isavar{x}\ \isavar{A}{\isacharparenright}{\kern0pt}{\isacharsemicolon}{\kern0pt}\ \isavar{ent}\ \isavar{{\isasymDelta}}\ {\isacharparenleft}{\kern0pt}\isaconst{gzms}\ {\isacharbrackleft}{\kern0pt}\isavar{x}{\isacharbrackright}{\kern0pt}\ {\isasymdownharpoonleft}\ \isavar{b}{\isacharparenright}{\kern0pt}{\isacharsemicolon}{\kern0pt}\ \isavar{ent}\ \isavar{{\isasymDelta}}\ {\isacharparenleft}{\kern0pt}\isavar{sS}\ \isavar{x}{\isacharparenright}{\kern0pt}{\isasymrbrakk}\ {\isasymLongrightarrow}\ \isavar{ent}\ \isavar{{\isasymDelta}}\ {\isacharparenleft}{\kern0pt}\isavar{sMem}\ \isavar{x}\ {\isacharparenleft}{\kern0pt}\isavar{sSep}\ \isavar{A}\ {\isacharparenleft}{\kern0pt}\isactrlbold {\isasymlambda}\isavar{b}{\isacharparenright}{\kern0pt}{\isacharparenright}{\kern0pt}{\isacharparenright}{\kern0pt}}%
}%
\SNIP{Hybrids-Paper-Statements:context:gz-det+1-0}{%
\isakeywordONE{context}\isamarkupfalse%
\ gz{\isacharunderscore}{\kern0pt}det%
}%
\SNIP{Hybrids-Paper-Statements:thm:gz-det-excl+3-0}{%
\isakeywordONE{thm}\isamarkupfalse%
\ gz{\isacharunderscore}{\kern0pt}det{\isacharunderscore}{\kern0pt}excl%
\isanewline%
}%
\SNIP{Hybrids-Paper-Statements:thm:gz-det-excl+3-1}{%
\isa{{\isasymlbrakk}\isaconst{gz{\isacharunderscore}{\kern0pt}det}\ \isavar{mem}\ \isavar{memp}\ \isavar{mpair}\ \isavar{muni}\ \isavar{mpow}\ \isavar{mrep}\ \isavar{msep}\ \isavar{momg}\ \isavar{mch}\ \isavar{gzh}\ \isavar{gzv}{\isacharsemicolon}{\kern0pt}\ \isavar{gzh}\ \isavar{{\isasymrho}}\ \isavar{t}\ \isavar{w}{\isasymrbrakk}\ {\isasymLongrightarrow}\ {\isacharparenleft}{\kern0pt}{\isasymforall}\isabound{w{\isacharprime}{\kern0pt}}{\isachardot}{\kern0pt}\ \isavar{gzh}\ \isavar{{\isasymrho}}\ \isavar{t}\ \isabound{w{\isacharprime}{\kern0pt}}\ {\isasymlongrightarrow}\ \isabound{w{\isacharprime}{\kern0pt}}\ {\isacharequal}{\kern0pt}\ \isavar{w}{\isacharparenright}{\kern0pt}\ {\isasymand}\ {\isacharparenleft}{\kern0pt}{\isasymforall}\isabound{r}{\isachardot}{\kern0pt}\ {\isasymnot}\ \isavar{gzv}\ \isavar{{\isasymrho}}\ \isavar{t}\ \isabound{r}{\isacharparenright}{\kern0pt}\isasep\isanewline%
}%
\SNIP{Hybrids-Paper-Statements:thm:gz-det-excl+3-2}{%
{\isasymlbrakk}\isaconst{gz{\isacharunderscore}{\kern0pt}det}\ \isavar{mem}\ \isavar{memp}\ \isavar{mpair}\ \isavar{muni}\ \isavar{mpow}\ \isavar{mrep}\ \isavar{msep}\ \isavar{momg}\ \isavar{mch}\ \isavar{gzh}\ \isavar{gzv}{\isacharsemicolon}{\kern0pt}\ \isavar{gzv}\ \isavar{{\isasymrho}}\ \isavar{t}\ \isavar{r}{\isasymrbrakk}\ {\isasymLongrightarrow}\ {\isacharparenleft}{\kern0pt}{\isasymforall}\isabound{r{\isacharprime}{\kern0pt}}{\isachardot}{\kern0pt}\ \isavar{gzv}\ \isavar{{\isasymrho}}\ \isavar{t}\ \isabound{r{\isacharprime}{\kern0pt}}\ {\isasymlongrightarrow}\ \isabound{r{\isacharprime}{\kern0pt}}\ {\isacharequal}{\kern0pt}\ \isavar{r}{\isacharparenright}{\kern0pt}\ {\isasymand}\ {\isacharparenleft}{\kern0pt}{\isasymforall}\isabound{w}{\isachardot}{\kern0pt}\ {\isasymnot}\ \isavar{gzh}\ \isavar{{\isasymrho}}\ \isavar{t}\ \isabound{w}{\isacharparenright}{\kern0pt}}%
}%
\SNIP{Hybrids-Paper-Statements:thm:gzv-unique+3-0}{%
\isakeywordONE{thm}\isamarkupfalse%
\ gzv{\isacharunderscore}{\kern0pt}unique%
\isanewline%
}%
\SNIP{Hybrids-Paper-Statements:thm:gzv-unique+3-1}{%
\isa{{\isasymlbrakk}\isaconst{gz{\isacharunderscore}{\kern0pt}det}\ \isavar{mem}\ \isavar{memp}\ \isavar{mpair}\ \isavar{muni}\ \isavar{mpow}\ \isavar{mrep}\ \isavar{msep}\ \isavar{momg}\ \isavar{mch}\ \isavar{gzh}\ \isavar{gzv}{\isacharsemicolon}{\kern0pt}\ \isavar{gzv}\ \isavar{{\isasymrho}}\ \isavar{t}\ \isavar{r}{\isacharsemicolon}{\kern0pt}\ \isavar{gzv}\ \isavar{{\isasymrho}}\ \isavar{t}\ \isavar{r{\isacharprime}{\kern0pt}}{\isasymrbrakk}\ {\isasymLongrightarrow}\ \isavar{r{\isacharprime}{\kern0pt}}\ {\isacharequal}{\kern0pt}\ \isavar{r}}%
}%
\SNIP{Hybrids-Paper-Statements:context:cl-allE+1-0}{%
\isakeywordONE{context}\isamarkupfalse%
\ cl{\isacharunderscore}{\kern0pt}allE%
}%
\SNIP{Hybrids-Paper-Statements:thm:ir-allE+13-0}{%
\isakeywordONE{thm}\isamarkupfalse%
\ ir{\isacharunderscore}{\kern0pt}allE%
\isanewline%
}%
\SNIP{Hybrids-Paper-Statements:thm:ir-allE+13-1}{%
\isa{{\isasymlbrakk}\isaconst{cl{\isacharunderscore}{\kern0pt}allE}\ \isavar{entails}\ \isavar{trmAll}{\isacharsemicolon}{\kern0pt}\ \isavar{entails}\ \isavar{{\isasymGamma}}\ {\isacharparenleft}{\kern0pt}\isavar{trmAll}\ \isavar{b}{\isacharparenright}{\kern0pt}{\isasymrbrakk}\ {\isasymLongrightarrow}\ \isavar{entails}\ {\isacharparenleft}{\kern0pt}{\isasymupharpoonleft}\isavar{{\isasymGamma}}{\isacharparenright}{\kern0pt}\ {\isacharparenleft}{\kern0pt}{\isacharbrackleft}{\kern0pt}{\isadigit{0}}\ {\isasymmapsto}\ \isavar{a}{\isacharbrackright}{\kern0pt}\ {\isasymdownharpoonright}\ \isavar{b}{\isacharparenright}{\kern0pt}}%
}%
\SNIP{Hybrids-Paper-Statements:context:ga-allE+1-0}{%
\isakeywordONE{context}\isamarkupfalse%
\ ga{\isacharunderscore}{\kern0pt}allE%
}%
\SNIP{Hybrids-Paper-Statements:thm:ir-allE+14-0}{%
\isakeywordONE{thm}\isamarkupfalse%
\ ir{\isacharunderscore}{\kern0pt}allE%
\isanewline%
}%
\SNIP{Hybrids-Paper-Statements:thm:ir-allE+14-1}{%
\isa{{\isasymlbrakk}\isaconst{ga{\isacharunderscore}{\kern0pt}allE}\ \isavar{entails}\ \isavar{trmAll}\ \isavar{trmNat}{\isacharsemicolon}{\kern0pt}\ \isavar{entails}\ \isavar{{\isasymGamma}}\ {\isacharparenleft}{\kern0pt}\isavar{trmAll}\ \isavar{c}{\isacharparenright}{\kern0pt}{\isacharsemicolon}{\kern0pt}\ \isavar{entails}\ \isavar{{\isasymGamma}}\ {\isacharparenleft}{\kern0pt}\isavar{trmNat}\ \isavar{a}{\isacharparenright}{\kern0pt}{\isasymrbrakk}\ {\isasymLongrightarrow}\ \isavar{entails}\ {\isacharparenleft}{\kern0pt}{\isasymupharpoonleft}\isavar{{\isasymGamma}}{\isacharparenright}{\kern0pt}\ {\isacharparenleft}{\kern0pt}{\isacharbrackleft}{\kern0pt}{\isadigit{0}}{\isasymZpinj}{\isasymupharpoonleft}\isavar{a}{\isacharbrackright}{\kern0pt}\isavar{c}{\isacharparenright}{\kern0pt}}%
}%
\SNIP{Hybrids-Paper-Statements:context:gd-allE+1-0}{%
\isakeywordONE{context}\isamarkupfalse%
\ gd{\isacharunderscore}{\kern0pt}allE%
}%
\SNIP{Hybrids-Paper-Statements:thm:ir-allE+15-0}{%
\isakeywordONE{thm}\isamarkupfalse%
\ ir{\isacharunderscore}{\kern0pt}allE%
\isanewline%
}%
\SNIP{Hybrids-Paper-Statements:thm:ir-allE+15-1}{%
\isa{{\isasymlbrakk}\isaconst{gd{\isacharunderscore}{\kern0pt}allE}\ \isavar{entails}\ \isavar{trmAll}\ \isavar{trmTypeObj}{\isacharsemicolon}{\kern0pt}\ \isavar{entails}\ \isavar{{\isasymGamma}}\ {\isacharparenleft}{\kern0pt}\isavar{trmAll}\ \isavar{b}{\isacharparenright}{\kern0pt}{\isacharsemicolon}{\kern0pt}\ \isavar{entails}\ \isavar{{\isasymGamma}}\ {\isacharparenleft}{\kern0pt}\isavar{trmTypeObj}\ \isavar{a}{\isacharparenright}{\kern0pt}{\isasymrbrakk}\ {\isasymLongrightarrow}\ \isavar{entails}\ {\isacharparenleft}{\kern0pt}{\isasymupharpoonleft}\isavar{{\isasymGamma}}{\isacharparenright}{\kern0pt}\ {\isacharparenleft}{\kern0pt}{\isacharbrackleft}{\kern0pt}{\isadigit{0}}\ {\isasymmapsto}\ {\isasymupharpoonleft}\isavar{a}{\isacharbrackright}{\kern0pt}\ {\isasymdownharpoonright}\ \isavar{b}{\isacharparenright}{\kern0pt}}%
}%
\SNIP{Hybrids-Paper-Statements:context:cl-allI+1-0}{%
\isakeywordONE{context}\isamarkupfalse%
\ cl{\isacharunderscore}{\kern0pt}allI%
}%
\SNIP{Hybrids-Paper-Statements:thm:ir-allI+13-0}{%
\isakeywordONE{thm}\isamarkupfalse%
\ ir{\isacharunderscore}{\kern0pt}allI%
\isanewline%
}%
\SNIP{Hybrids-Paper-Statements:thm:ir-allI+13-1}{%
\isa{{\isasymlbrakk}\isaconst{cl{\isacharunderscore}{\kern0pt}allI}\ \isavar{entails}\ \isavar{trmAll}{\isacharsemicolon}{\kern0pt}\ \isavar{entails}\ {\isacharparenleft}{\kern0pt}{\isasymupharpoonleft}\isavar{{\isasymGamma}}{\isacharparenright}{\kern0pt}\ \isavar{b}{\isasymrbrakk}\ {\isasymLongrightarrow}\ \isavar{entails}\ \isavar{{\isasymGamma}}\ {\isacharparenleft}{\kern0pt}\isavar{trmAll}\ \isavar{b}{\isacharparenright}{\kern0pt}}%
}%
\SNIP{Hybrids-Paper-Statements:context:ga-allI+1-0}{%
\isakeywordONE{context}\isamarkupfalse%
\ ga{\isacharunderscore}{\kern0pt}allI%
}%
\SNIP{Hybrids-Paper-Statements:thm:ir-allI+14-0}{%
\isakeywordONE{thm}\isamarkupfalse%
\ ir{\isacharunderscore}{\kern0pt}allI%
\isanewline%
}%
\SNIP{Hybrids-Paper-Statements:thm:ir-allI+14-1}{%
\isa{{\isasymlbrakk}\isaconst{ga{\isacharunderscore}{\kern0pt}allI}\ \isavar{entails}\ \isavar{trmAll}\ \isavar{trmNat}{\isacharsemicolon}{\kern0pt}\ \isavar{entails}\ {\isacharparenleft}{\kern0pt}\isavar{trmNat}\ \isactrlbold v\isactrlsub {\isadigit{0}}\ {\isasymtriangleright}\ {\isasymupharpoonleft}\isavar{{\isasymGamma}}{\isacharparenright}{\kern0pt}\ \isavar{c}{\isasymrbrakk}\ {\isasymLongrightarrow}\ \isavar{entails}\ \isavar{{\isasymGamma}}\ {\isacharparenleft}{\kern0pt}\isavar{trmAll}\ \isavar{c}{\isacharparenright}{\kern0pt}}%
}%
\SNIP{Hybrids-Paper-Statements:context:gd-allI+1-0}{%
\isakeywordONE{context}\isamarkupfalse%
\ gd{\isacharunderscore}{\kern0pt}allI%
}%
\SNIP{Hybrids-Paper-Statements:thm:ir-allI+15-0}{%
\isakeywordONE{thm}\isamarkupfalse%
\ ir{\isacharunderscore}{\kern0pt}allI%
\isanewline%
}%
\SNIP{Hybrids-Paper-Statements:thm:ir-allI+15-1}{%
\isa{{\isasymlbrakk}\isaconst{gd{\isacharunderscore}{\kern0pt}allI}\ \isavar{entails}\ \isavar{trmAll}\ \isavar{trmTypeObj}{\isacharsemicolon}{\kern0pt}\ \isavar{entails}\ {\isacharparenleft}{\kern0pt}\isavar{trmTypeObj}\ \isactrlbold v\isactrlsub {\isadigit{0}}\ {\isasymtriangleright}\ {\isasymupharpoonleft}\isavar{{\isasymGamma}}{\isacharparenright}{\kern0pt}\ \isavar{b}{\isasymrbrakk}\ {\isasymLongrightarrow}\ \isavar{entails}\ \isavar{{\isasymGamma}}\ {\isacharparenleft}{\kern0pt}\isavar{trmAll}\ \isavar{b}{\isacharparenright}{\kern0pt}}%
}%
\SNIP{Hybrids-Paper-Statements:context:ga-allTI+1-0}{%
\isakeywordONE{context}\isamarkupfalse%
\ ga{\isacharunderscore}{\kern0pt}allTI%
}%
\SNIP{Hybrids-Paper-Statements:thm:ir-allTI+5-0}{%
\isakeywordONE{thm}\isamarkupfalse%
\ ir{\isacharunderscore}{\kern0pt}allTI%
\isanewline%
}%
\SNIP{Hybrids-Paper-Statements:thm:ir-allTI+5-1}{%
\isa{{\isasymlbrakk}\isaconst{ga{\isacharunderscore}{\kern0pt}allTI}\ \isavar{entails}\ \isavar{trmAll}\ \isavar{trmTypeBool}{\isacharsemicolon}{\kern0pt}\ \isavar{entails}\ \isavar{{\isasymGamma}}\ {\isacharparenleft}{\kern0pt}\isavar{trmAll}\ {\isacharparenleft}{\kern0pt}\isavar{trmTypeBool}\ \isavar{b}{\isacharparenright}{\kern0pt}{\isacharparenright}{\kern0pt}{\isasymrbrakk}\ {\isasymLongrightarrow}\ \isavar{entails}\ \isavar{{\isasymGamma}}\ {\isacharparenleft}{\kern0pt}\isavar{trmTypeBool}\ {\isacharparenleft}{\kern0pt}\isavar{trmAll}\ \isavar{b}{\isacharparenright}{\kern0pt}{\isacharparenright}{\kern0pt}}%
}%
\SNIP{Hybrids-Paper-Statements:context:ir-cut+1-0}{%
\isakeywordONE{context}\isamarkupfalse%
\ ir{\isacharunderscore}{\kern0pt}cut%
}%
\SNIP{Hybrids-Paper-Statements:thm:ir-cut+11-0}{%
\isakeywordONE{thm}\isamarkupfalse%
\ ir{\isacharunderscore}{\kern0pt}cut%
\isanewline%
}%
\SNIP{Hybrids-Paper-Statements:thm:ir-cut+11-1}{%
\isa{{\isasymlbrakk}\isaconst{ir{\isacharunderscore}{\kern0pt}cut}\ \isavar{entails}{\isacharsemicolon}{\kern0pt}\ \isavar{entails}\ \isavar{{\isasymGamma}}\ \isavar{a}{\isacharsemicolon}{\kern0pt}\ \isavar{entails}\ {\isacharparenleft}{\kern0pt}\isavar{a}\ {\isasymtriangleright}\ \isavar{{\isasymGamma}}{\isacharparenright}{\kern0pt}\ \isavar{c}{\isasymrbrakk}\ {\isasymLongrightarrow}\ \isavar{entails}\ \isavar{{\isasymGamma}}\ \isavar{c}}%
}%
\SNIP{Hybrids-Paper-Statements:context:gd-disj+1-0}{%
\isakeywordONE{context}\isamarkupfalse%
\ gd{\isacharunderscore}{\kern0pt}disj%
}%
\SNIP{Hybrids-Paper-Statements:thm:ir-disjE1+11-0}{%
\isakeywordONE{thm}\isamarkupfalse%
\ ir{\isacharunderscore}{\kern0pt}disjE{\isadigit{1}}%
\isanewline%
}%
\SNIP{Hybrids-Paper-Statements:thm:ir-disjE1+11-1}{%
\isa{{\isasymlbrakk}\isaconst{gd{\isacharunderscore}{\kern0pt}disj}\ \isavar{wff}\ \isavar{entails}\ \isavar{trmTypeTrue}\ \isavar{trmTypeFalse}\ \isavar{trmOr}{\isacharsemicolon}{\kern0pt}\ \isavar{entails}\ \isavar{{\isasymGamma}}\ {\isacharparenleft}{\kern0pt}\isavar{trmTypeTrue}\ {\isacharparenleft}{\kern0pt}\isavar{trmOr}\ \isavar{a}\ \isavar{b}{\isacharparenright}{\kern0pt}{\isacharparenright}{\kern0pt}{\isacharsemicolon}{\kern0pt}\ \isavar{entails}\ {\isacharparenleft}{\kern0pt}\isavar{trmTypeTrue}\ \isavar{a}\ {\isasymtriangleright}\ \isavar{{\isasymGamma}}{\isacharparenright}{\kern0pt}\ \isavar{c}{\isacharsemicolon}{\kern0pt}\ \isavar{entails}\ {\isacharparenleft}{\kern0pt}\isavar{trmTypeTrue}\ \isavar{b}\ {\isasymtriangleright}\ \isavar{{\isasymGamma}}{\isacharparenright}{\kern0pt}\ \isavar{c}{\isasymrbrakk}\ {\isasymLongrightarrow}\ \isavar{entails}\ \isavar{{\isasymGamma}}\ \isavar{c}}%
}%
\SNIP{Hybrids-Paper-Statements:thm:ir-disjE2+10-0}{%
\isakeywordONE{thm}\isamarkupfalse%
\ ir{\isacharunderscore}{\kern0pt}disjE{\isadigit{2}}%
\isanewline%
}%
\SNIP{Hybrids-Paper-Statements:thm:ir-disjE2+10-1}{%
\isa{{\isasymlbrakk}\isaconst{gd{\isacharunderscore}{\kern0pt}disj}\ \isavar{wff}\ \isavar{entails}\ \isavar{trmTypeTrue}\ \isavar{trmTypeFalse}\ \isavar{trmOr}{\isacharsemicolon}{\kern0pt}\ \isavar{entails}\ \isavar{{\isasymGamma}}\ {\isacharparenleft}{\kern0pt}\isavar{trmTypeFalse}\ {\isacharparenleft}{\kern0pt}\isavar{trmOr}\ \isavar{a}\ \isavar{b}{\isacharparenright}{\kern0pt}{\isacharparenright}{\kern0pt}{\isasymrbrakk}\ {\isasymLongrightarrow}\ \isavar{entails}\ \isavar{{\isasymGamma}}\ {\isacharparenleft}{\kern0pt}\isavar{trmTypeFalse}\ \isavar{a}{\isacharparenright}{\kern0pt}}%
}%
\SNIP{Hybrids-Paper-Statements:thm:ir-disjE3+10-0}{%
\isakeywordONE{thm}\isamarkupfalse%
\ ir{\isacharunderscore}{\kern0pt}disjE{\isadigit{3}}%
\isanewline%
}%
\SNIP{Hybrids-Paper-Statements:thm:ir-disjE3+10-1}{%
\isa{{\isasymlbrakk}\isaconst{gd{\isacharunderscore}{\kern0pt}disj}\ \isavar{wff}\ \isavar{entails}\ \isavar{trmTypeTrue}\ \isavar{trmTypeFalse}\ \isavar{trmOr}{\isacharsemicolon}{\kern0pt}\ \isavar{entails}\ \isavar{{\isasymGamma}}\ {\isacharparenleft}{\kern0pt}\isavar{trmTypeFalse}\ {\isacharparenleft}{\kern0pt}\isavar{trmOr}\ \isavar{a}\ \isavar{b}{\isacharparenright}{\kern0pt}{\isacharparenright}{\kern0pt}{\isasymrbrakk}\ {\isasymLongrightarrow}\ \isavar{entails}\ \isavar{{\isasymGamma}}\ {\isacharparenleft}{\kern0pt}\isavar{trmTypeFalse}\ \isavar{b}{\isacharparenright}{\kern0pt}}%
}%
\SNIP{Hybrids-Paper-Statements:thm:ir-disjI1+12-0}{%
\isakeywordONE{thm}\isamarkupfalse%
\ ir{\isacharunderscore}{\kern0pt}disjI{\isadigit{1}}%
\isanewline%
}%
\SNIP{Hybrids-Paper-Statements:thm:ir-disjI1+12-1}{%
\isa{{\isasymlbrakk}\isaconst{gd{\isacharunderscore}{\kern0pt}disj}\ \isavar{wff}\ \isavar{entails}\ \isavar{trmTypeTrue}\ \isavar{trmTypeFalse}\ \isavar{trmOr}{\isacharsemicolon}{\kern0pt}\ \isavar{entails}\ \isavar{{\isasymGamma}}\ {\isacharparenleft}{\kern0pt}\isavar{trmTypeTrue}\ \isavar{a}{\isacharparenright}{\kern0pt}{\isacharsemicolon}{\kern0pt}\ \isavar{wff}\ \isavar{b}{\isasymrbrakk}\ {\isasymLongrightarrow}\ \isavar{entails}\ \isavar{{\isasymGamma}}\ {\isacharparenleft}{\kern0pt}\isavar{trmTypeTrue}\ {\isacharparenleft}{\kern0pt}\isavar{trmOr}\ \isavar{a}\ \isavar{b}{\isacharparenright}{\kern0pt}{\isacharparenright}{\kern0pt}}%
}%
\SNIP{Hybrids-Paper-Statements:thm:ir-disjI2+12-0}{%
\isakeywordONE{thm}\isamarkupfalse%
\ ir{\isacharunderscore}{\kern0pt}disjI{\isadigit{2}}%
\isanewline%
}%
\SNIP{Hybrids-Paper-Statements:thm:ir-disjI2+12-1}{%
\isa{{\isasymlbrakk}\isaconst{gd{\isacharunderscore}{\kern0pt}disj}\ \isavar{wff}\ \isavar{entails}\ \isavar{trmTypeTrue}\ \isavar{trmTypeFalse}\ \isavar{trmOr}{\isacharsemicolon}{\kern0pt}\ \isavar{entails}\ \isavar{{\isasymGamma}}\ {\isacharparenleft}{\kern0pt}\isavar{trmTypeTrue}\ \isavar{b}{\isacharparenright}{\kern0pt}{\isacharsemicolon}{\kern0pt}\ \isavar{wff}\ \isavar{a}{\isasymrbrakk}\ {\isasymLongrightarrow}\ \isavar{entails}\ \isavar{{\isasymGamma}}\ {\isacharparenleft}{\kern0pt}\isavar{trmTypeTrue}\ {\isacharparenleft}{\kern0pt}\isavar{trmOr}\ \isavar{a}\ \isavar{b}{\isacharparenright}{\kern0pt}{\isacharparenright}{\kern0pt}}%
}%
\SNIP{Hybrids-Paper-Statements:thm:ir-disjI3+10-0}{%
\isakeywordONE{thm}\isamarkupfalse%
\ ir{\isacharunderscore}{\kern0pt}disjI{\isadigit{3}}%
\isanewline%
}%
\SNIP{Hybrids-Paper-Statements:thm:ir-disjI3+10-1}{%
\isa{{\isasymlbrakk}\isaconst{gd{\isacharunderscore}{\kern0pt}disj}\ \isavar{wff}\ \isavar{entails}\ \isavar{trmTypeTrue}\ \isavar{trmTypeFalse}\ \isavar{trmOr}{\isacharsemicolon}{\kern0pt}\ \isavar{entails}\ \isavar{{\isasymGamma}}\ {\isacharparenleft}{\kern0pt}\isavar{trmTypeFalse}\ \isavar{a}{\isacharparenright}{\kern0pt}{\isacharsemicolon}{\kern0pt}\ \isavar{entails}\ \isavar{{\isasymGamma}}\ {\isacharparenleft}{\kern0pt}\isavar{trmTypeFalse}\ \isavar{b}{\isacharparenright}{\kern0pt}{\isasymrbrakk}\ {\isasymLongrightarrow}\ \isavar{entails}\ \isavar{{\isasymGamma}}\ {\isacharparenleft}{\kern0pt}\isavar{trmTypeFalse}\ {\isacharparenleft}{\kern0pt}\isavar{trmOr}\ \isavar{a}\ \isavar{b}{\isacharparenright}{\kern0pt}{\isacharparenright}{\kern0pt}}%
}%
\SNIP{Hybrids-Paper-Statements:context:cl-prop-disj+1-0}{%
\isakeywordONE{context}\isamarkupfalse%
\ cl{\isacharunderscore}{\kern0pt}prop{\isacharunderscore}{\kern0pt}disj%
}%
\SNIP{Hybrids-Paper-Statements:thm:ir-disjE2+11-0}{%
\isakeywordONE{thm}\isamarkupfalse%
\ ir{\isacharunderscore}{\kern0pt}disjE{\isadigit{2}}%
\isanewline%
}%
\SNIP{Hybrids-Paper-Statements:thm:ir-disjE2+11-1}{%
\isa{{\isasymlbrakk}\isaconst{cl{\isacharunderscore}{\kern0pt}prop{\isacharunderscore}{\kern0pt}disj}\ \isavar{wff}\ \isavar{entails}\ \isavar{trmNeg}\ \isavar{trmOr}{\isacharsemicolon}{\kern0pt}\ \isavar{entails}\ \isavar{{\isasymGamma}}\ {\isacharparenleft}{\kern0pt}\isavar{trmNeg}\ {\isacharparenleft}{\kern0pt}\isavar{trmOr}\ \isavar{a}\ \isavar{b}{\isacharparenright}{\kern0pt}{\isacharparenright}{\kern0pt}{\isasymrbrakk}\ {\isasymLongrightarrow}\ \isavar{entails}\ \isavar{{\isasymGamma}}\ {\isacharparenleft}{\kern0pt}\isavar{trmNeg}\ \isavar{a}{\isacharparenright}{\kern0pt}}%
}%
\SNIP{Hybrids-Paper-Statements:thm:ir-disjE3+11-0}{%
\isakeywordONE{thm}\isamarkupfalse%
\ ir{\isacharunderscore}{\kern0pt}disjE{\isadigit{3}}%
\isanewline%
}%
\SNIP{Hybrids-Paper-Statements:thm:ir-disjE3+11-1}{%
\isa{{\isasymlbrakk}\isaconst{cl{\isacharunderscore}{\kern0pt}prop{\isacharunderscore}{\kern0pt}disj}\ \isavar{wff}\ \isavar{entails}\ \isavar{trmNeg}\ \isavar{trmOr}{\isacharsemicolon}{\kern0pt}\ \isavar{entails}\ \isavar{{\isasymGamma}}\ {\isacharparenleft}{\kern0pt}\isavar{trmNeg}\ {\isacharparenleft}{\kern0pt}\isavar{trmOr}\ \isavar{a}\ \isavar{b}{\isacharparenright}{\kern0pt}{\isacharparenright}{\kern0pt}{\isasymrbrakk}\ {\isasymLongrightarrow}\ \isavar{entails}\ \isavar{{\isasymGamma}}\ {\isacharparenleft}{\kern0pt}\isavar{trmNeg}\ \isavar{b}{\isacharparenright}{\kern0pt}}%
}%
\SNIP{Hybrids-Paper-Statements:thm:ir-disjI3+11-0}{%
\isakeywordONE{thm}\isamarkupfalse%
\ ir{\isacharunderscore}{\kern0pt}disjI{\isadigit{3}}%
\isanewline%
}%
\SNIP{Hybrids-Paper-Statements:thm:ir-disjI3+11-1}{%
\isa{{\isasymlbrakk}\isaconst{cl{\isacharunderscore}{\kern0pt}prop{\isacharunderscore}{\kern0pt}disj}\ \isavar{wff}\ \isavar{entails}\ \isavar{trmNeg}\ \isavar{trmOr}{\isacharsemicolon}{\kern0pt}\ \isavar{entails}\ \isavar{{\isasymGamma}}\ {\isacharparenleft}{\kern0pt}\isavar{trmNeg}\ \isavar{a}{\isacharparenright}{\kern0pt}{\isacharsemicolon}{\kern0pt}\ \isavar{entails}\ \isavar{{\isasymGamma}}\ {\isacharparenleft}{\kern0pt}\isavar{trmNeg}\ \isavar{b}{\isacharparenright}{\kern0pt}{\isasymrbrakk}\ {\isasymLongrightarrow}\ \isavar{entails}\ \isavar{{\isasymGamma}}\ {\isacharparenleft}{\kern0pt}\isavar{trmNeg}\ {\isacharparenleft}{\kern0pt}\isavar{trmOr}\ \isavar{a}\ \isavar{b}{\isacharparenright}{\kern0pt}{\isacharparenright}{\kern0pt}}%
}%
\SNIP{Hybrids-Paper-Statements:context:cl-disj+1-0}{%
\isakeywordONE{context}\isamarkupfalse%
\ cl{\isacharunderscore}{\kern0pt}disj%
}%
\SNIP{Hybrids-Paper-Statements:thm:ir-disjI1+13-0}{%
\isakeywordONE{thm}\isamarkupfalse%
\ ir{\isacharunderscore}{\kern0pt}disjI{\isadigit{1}}%
\isanewline%
}%
\SNIP{Hybrids-Paper-Statements:thm:ir-disjI1+13-1}{%
\isa{{\isasymlbrakk}\isaconst{cl{\isacharunderscore}{\kern0pt}disj}\ \isavar{entails}\ \isavar{trmOr}{\isacharsemicolon}{\kern0pt}\ \isavar{entails}\ \isavar{{\isasymGamma}}\ \isavar{a}{\isasymrbrakk}\ {\isasymLongrightarrow}\ \isavar{entails}\ \isavar{{\isasymGamma}}\ {\isacharparenleft}{\kern0pt}\isavar{trmOr}\ \isavar{a}\ \isavar{b}{\isacharparenright}{\kern0pt}}%
}%
\SNIP{Hybrids-Paper-Statements:thm:ir-disjI2+13-0}{%
\isakeywordONE{thm}\isamarkupfalse%
\ ir{\isacharunderscore}{\kern0pt}disjI{\isadigit{2}}%
\isanewline%
}%
\SNIP{Hybrids-Paper-Statements:thm:ir-disjI2+13-1}{%
\isa{{\isasymlbrakk}\isaconst{cl{\isacharunderscore}{\kern0pt}disj}\ \isavar{entails}\ \isavar{trmOr}{\isacharsemicolon}{\kern0pt}\ \isavar{entails}\ \isavar{{\isasymGamma}}\ \isavar{b}{\isasymrbrakk}\ {\isasymLongrightarrow}\ \isavar{entails}\ \isavar{{\isasymGamma}}\ {\isacharparenleft}{\kern0pt}\isavar{trmOr}\ \isavar{a}\ \isavar{b}{\isacharparenright}{\kern0pt}}%
}%
\SNIP{Hybrids-Paper-Statements:context:cl-dnegE+1-0}{%
\isakeywordONE{context}\isamarkupfalse%
\ cl{\isacharunderscore}{\kern0pt}dnegE%
}%
\SNIP{Hybrids-Paper-Statements:thm:ir-dnegE+10-0}{%
\isakeywordONE{thm}\isamarkupfalse%
\ ir{\isacharunderscore}{\kern0pt}dnegE%
\isanewline%
}%
\SNIP{Hybrids-Paper-Statements:thm:ir-dnegE+10-1}{%
\isa{{\isasymlbrakk}\isaconst{cl{\isacharunderscore}{\kern0pt}dnegE}\ \isavar{entails}\ \isavar{trmNeg}{\isacharsemicolon}{\kern0pt}\ \isavar{entails}\ \isavar{{\isasymGamma}}\ {\isacharparenleft}{\kern0pt}\isavar{trmNeg}\ {\isacharparenleft}{\kern0pt}\isavar{trmNeg}\ \isavar{a}{\isacharparenright}{\kern0pt}{\isacharparenright}{\kern0pt}{\isasymrbrakk}\ {\isasymLongrightarrow}\ \isavar{entails}\ \isavar{{\isasymGamma}}\ \isavar{a}}%
}%
\SNIP{Hybrids-Paper-Statements:context:gd-neg+1-0}{%
\isakeywordONE{context}\isamarkupfalse%
\ gd{\isacharunderscore}{\kern0pt}neg%
}%
\SNIP{Hybrids-Paper-Statements:thm:ir-dnegE+11-0}{%
\isakeywordONE{thm}\isamarkupfalse%
\ ir{\isacharunderscore}{\kern0pt}dnegE%
\isanewline%
}%
\SNIP{Hybrids-Paper-Statements:thm:ir-dnegE+11-1}{%
\isa{{\isasymlbrakk}\isaconst{gd{\isacharunderscore}{\kern0pt}neg}\ \isavar{entails}\ \isavar{trmTypeTrue}\ \isavar{trmTypeFalse}\ \isavar{trmNeg}{\isacharsemicolon}{\kern0pt}\ \isavar{entails}\ \isavar{{\isasymGamma}}\ {\isacharparenleft}{\kern0pt}\isavar{trmTypeTrue}\ {\isacharparenleft}{\kern0pt}\isavar{trmNeg}\ {\isacharparenleft}{\kern0pt}\isavar{trmNeg}\ \isavar{a}{\isacharparenright}{\kern0pt}{\isacharparenright}{\kern0pt}{\isacharparenright}{\kern0pt}{\isasymrbrakk}\ {\isasymLongrightarrow}\ \isavar{entails}\ \isavar{{\isasymGamma}}\ {\isacharparenleft}{\kern0pt}\isavar{trmTypeTrue}\ \isavar{a}{\isacharparenright}{\kern0pt}}%
}%
\SNIP{Hybrids-Paper-Statements:thm:ir-dnegI+10-0}{%
\isakeywordONE{thm}\isamarkupfalse%
\ ir{\isacharunderscore}{\kern0pt}dnegI%
\isanewline%
}%
\SNIP{Hybrids-Paper-Statements:thm:ir-dnegI+10-1}{%
\isa{{\isasymlbrakk}\isaconst{gd{\isacharunderscore}{\kern0pt}neg}\ \isavar{entails}\ \isavar{trmTypeTrue}\ \isavar{trmTypeFalse}\ \isavar{trmNeg}{\isacharsemicolon}{\kern0pt}\ \isavar{entails}\ \isavar{{\isasymGamma}}\ {\isacharparenleft}{\kern0pt}\isavar{trmTypeTrue}\ \isavar{a}{\isacharparenright}{\kern0pt}{\isasymrbrakk}\ {\isasymLongrightarrow}\ \isavar{entails}\ \isavar{{\isasymGamma}}\ {\isacharparenleft}{\kern0pt}\isavar{trmTypeTrue}\ {\isacharparenleft}{\kern0pt}\isavar{trmNeg}\ {\isacharparenleft}{\kern0pt}\isavar{trmNeg}\ \isavar{a}{\isacharparenright}{\kern0pt}{\isacharparenright}{\kern0pt}{\isacharparenright}{\kern0pt}}%
}%
\SNIP{Hybrids-Paper-Statements:context:cl-prop-neg+1-0}{%
\isakeywordONE{context}\isamarkupfalse%
\ cl{\isacharunderscore}{\kern0pt}prop{\isacharunderscore}{\kern0pt}neg%
}%
\SNIP{Hybrids-Paper-Statements:thm:ir-dnegI+11-0}{%
\isakeywordONE{thm}\isamarkupfalse%
\ ir{\isacharunderscore}{\kern0pt}dnegI%
\isanewline%
}%
\SNIP{Hybrids-Paper-Statements:thm:ir-dnegI+11-1}{%
\isa{{\isasymlbrakk}\isaconst{cl{\isacharunderscore}{\kern0pt}prop{\isacharunderscore}{\kern0pt}neg}\ \isavar{wff}\ \isavar{entails}\ \isavar{trmNeg}{\isacharsemicolon}{\kern0pt}\ \isavar{entails}\ \isavar{{\isasymGamma}}\ \isavar{a}{\isasymrbrakk}\ {\isasymLongrightarrow}\ \isavar{entails}\ \isavar{{\isasymGamma}}\ {\isacharparenleft}{\kern0pt}\isavar{trmNeg}\ {\isacharparenleft}{\kern0pt}\isavar{trmNeg}\ \isavar{a}{\isacharparenright}{\kern0pt}{\isacharparenright}{\kern0pt}}%
}%
\SNIP{Hybrids-Paper-Statements:thm:ir-negE+12-0}{%
\isakeywordONE{thm}\isamarkupfalse%
\ ir{\isacharunderscore}{\kern0pt}negE%
\isanewline%
}%
\SNIP{Hybrids-Paper-Statements:thm:ir-negE+12-1}{%
\isa{{\isasymlbrakk}\isaconst{cl{\isacharunderscore}{\kern0pt}prop{\isacharunderscore}{\kern0pt}neg}\ \isavar{wff}\ \isavar{entails}\ \isavar{trmNeg}{\isacharsemicolon}{\kern0pt}\ \isavar{wff}\ \isavar{c}{\isacharsemicolon}{\kern0pt}\ \isavar{entails}\ \isavar{{\isasymGamma}}\ {\isacharparenleft}{\kern0pt}\isavar{trmNeg}\ \isavar{a}{\isacharparenright}{\kern0pt}{\isacharsemicolon}{\kern0pt}\ \isavar{entails}\ \isavar{{\isasymGamma}}\ \isavar{a}{\isasymrbrakk}\ {\isasymLongrightarrow}\ \isavar{entails}\ \isavar{{\isasymGamma}}\ \isavar{c}}%
}%
\SNIP{Hybrids-Paper-Statements:context:ga-eqTI+1-0}{%
\isakeywordONE{context}\isamarkupfalse%
\ ga{\isacharunderscore}{\kern0pt}eqTI%
}%
\SNIP{Hybrids-Paper-Statements:thm:ir-eqTI+9-0}{%
\isakeywordONE{thm}\isamarkupfalse%
\ ir{\isacharunderscore}{\kern0pt}eqTI%
\isanewline%
}%
\SNIP{Hybrids-Paper-Statements:thm:ir-eqTI+9-1}{%
\isa{{\isasymlbrakk}\isaconst{ga{\isacharunderscore}{\kern0pt}eqTI}\ \isavar{entails}\ \isavar{trmEq}\ \isavar{trmNat}\ \isavar{trmTypeBool}{\isacharsemicolon}{\kern0pt}\ \isavar{entails}\ \isavar{{\isasymGamma}}\ {\isacharparenleft}{\kern0pt}\isavar{trmNat}\ \isavar{a}{\isacharparenright}{\kern0pt}{\isacharsemicolon}{\kern0pt}\ \isavar{entails}\ \isavar{{\isasymGamma}}\ {\isacharparenleft}{\kern0pt}\isavar{trmNat}\ \isavar{b}{\isacharparenright}{\kern0pt}{\isasymrbrakk}\ {\isasymLongrightarrow}\ \isavar{entails}\ \isavar{{\isasymGamma}}\ {\isacharparenleft}{\kern0pt}\isavar{trmTypeBool}\ {\isacharparenleft}{\kern0pt}\isavar{trmEq}\ \isavar{a}\ \isavar{b}{\isacharparenright}{\kern0pt}{\isacharparenright}{\kern0pt}}%
}%
\SNIP{Hybrids-Paper-Statements:context:ir-hyp+1-0}{%
\isakeywordONE{context}\isamarkupfalse%
\ ir{\isacharunderscore}{\kern0pt}hyp%
}%
\SNIP{Hybrids-Paper-Statements:thm:ir-hyp+11-0}{%
\isakeywordONE{thm}\isamarkupfalse%
\ ir{\isacharunderscore}{\kern0pt}hyp%
\isanewline%
}%
\SNIP{Hybrids-Paper-Statements:thm:ir-hyp+11-1}{%
\isa{{\isasymlbrakk}\isaconst{ir{\isacharunderscore}{\kern0pt}hyp}\ \isavar{wff}\ \isavar{entails}{\isacharsemicolon}{\kern0pt}\ \isavar{wff}\ \isavar{c}{\isasymrbrakk}\ {\isasymLongrightarrow}\ \isavar{entails}\ {\isacharparenleft}{\kern0pt}\isavar{c}\ {\isasymtriangleright}\ \isavar{{\isasymGamma}}{\isacharparenright}{\kern0pt}\ \isavar{c}}%
}%
\SNIP{Hybrids-Paper-Statements:context:gd-prop-minimal+1-0}{%
\isakeywordONE{context}\isamarkupfalse%
\ gd{\isacharunderscore}{\kern0pt}prop{\isacharunderscore}{\kern0pt}minimal%
}%
\SNIP{Hybrids-Paper-Statements:thm:ir-impTI+9-0}{%
\isakeywordONE{thm}\isamarkupfalse%
\ ir{\isacharunderscore}{\kern0pt}impTI%
\isanewline%
}%
\SNIP{Hybrids-Paper-Statements:thm:ir-impTI+9-1}{%
\isa{{\isasymlbrakk}\isaconst{gd{\isacharunderscore}{\kern0pt}prop{\isacharunderscore}{\kern0pt}minimal}\ \isavar{wft}\ \isavar{wff}\ \isavar{entails}\ \isavar{trmNeg}\ \isavar{trmOr}{\isacharsemicolon}{\kern0pt}\ \isavar{entails}\ \isavar{{\isasymGamma}}\ {\isacharparenleft}{\kern0pt}\isaconst{trm{\isacharunderscore}{\kern0pt}type{\isacharunderscore}{\kern0pt}bool{\isacharunderscore}{\kern0pt}def{\isachardot}{\kern0pt}trmTypeBool}\ \isavar{trmNeg}\ \isavar{trmOr}\ \isavar{p}{\isacharparenright}{\kern0pt}{\isacharsemicolon}{\kern0pt}\ \isavar{entails}\ \isavar{{\isasymGamma}}\ {\isacharparenleft}{\kern0pt}\isaconst{trm{\isacharunderscore}{\kern0pt}type{\isacharunderscore}{\kern0pt}bool{\isacharunderscore}{\kern0pt}def{\isachardot}{\kern0pt}trmTypeBool}\ \isavar{trmNeg}\ \isavar{trmOr}\ \isavar{q}{\isacharparenright}{\kern0pt}{\isasymrbrakk}\ {\isasymLongrightarrow}\ \isavar{entails}\ \isavar{{\isasymGamma}}\ {\isacharparenleft}{\kern0pt}\isaconst{trm{\isacharunderscore}{\kern0pt}type{\isacharunderscore}{\kern0pt}bool{\isacharunderscore}{\kern0pt}def{\isachardot}{\kern0pt}trmTypeBool}\ \isavar{trmNeg}\ \isavar{trmOr}\ {\isacharparenleft}{\kern0pt}\isaconst{trm{\isacharunderscore}{\kern0pt}imp{\isacharunderscore}{\kern0pt}def{\isachardot}{\kern0pt}trmImp}\ \isavar{trmNeg}\ \isavar{trmOr}\ \isavar{p}\ \isavar{q}{\isacharparenright}{\kern0pt}{\isacharparenright}{\kern0pt}}%
}%
\SNIP{Hybrids-Paper-Statements:context:gd-prop-neg-truth+1-0}{%
\isakeywordONE{context}\isamarkupfalse%
\ gd{\isacharunderscore}{\kern0pt}prop{\isacharunderscore}{\kern0pt}neg{\isacharunderscore}{\kern0pt}truth%
}%
\SNIP{Hybrids-Paper-Statements:thm:ir-negE+13-0}{%
\isakeywordONE{thm}\isamarkupfalse%
\ ir{\isacharunderscore}{\kern0pt}negE%
\isanewline%
}%
\SNIP{Hybrids-Paper-Statements:thm:ir-negE+13-1}{%
\isa{{\isasymlbrakk}\isaconst{gd{\isacharunderscore}{\kern0pt}prop{\isacharunderscore}{\kern0pt}neg{\isacharunderscore}{\kern0pt}truth}\ \isavar{wff}\ \isavar{entails}\ \isavar{trmTypeTrue}\ \isavar{trmTypeFalse}\ \isavar{trmNeg}{\isacharsemicolon}{\kern0pt}\ \isavar{wff}\ \isavar{a}{\isacharsemicolon}{\kern0pt}\ \isavar{wff}\ \isavar{c}{\isasymrbrakk}\ {\isasymLongrightarrow}\ \isavar{entails}\ {\isacharparenleft}{\kern0pt}\isavar{trmTypeTrue}\ {\isacharparenleft}{\kern0pt}\isavar{trmNeg}\ \isavar{a}{\isacharparenright}{\kern0pt}\ {\isasymtriangleright}\ \isavar{trmTypeTrue}\ \isavar{a}\ {\isasymtriangleright}\ \isavar{{\isasymGamma}}{\isacharparenright}{\kern0pt}\ \isavar{c}}%
}%
\SNIP{Hybrids-Paper-Statements:context:gd-prop-neg-type+1-0}{%
\isakeywordONE{context}\isamarkupfalse%
\ gd{\isacharunderscore}{\kern0pt}prop{\isacharunderscore}{\kern0pt}neg{\isacharunderscore}{\kern0pt}type%
}%
\SNIP{Hybrids-Paper-Statements:thm:ir-negTI+9-0}{%
\isakeywordONE{thm}\isamarkupfalse%
\ ir{\isacharunderscore}{\kern0pt}negTI%
\isanewline%
}%
\SNIP{Hybrids-Paper-Statements:thm:ir-negTI+9-1}{%
\isa{{\isasymlbrakk}\isaconst{gd{\isacharunderscore}{\kern0pt}prop{\isacharunderscore}{\kern0pt}neg{\isacharunderscore}{\kern0pt}type}\ \isavar{wff}\ \isavar{entails}\ \isavar{trmTypeTrue}\ \isavar{trmTypeFalse}\ \isavar{trmTypeBool}\ \isavar{trmNeg}{\isacharsemicolon}{\kern0pt}\ \isavar{entails}\ \isavar{{\isasymGamma}}\ {\isacharparenleft}{\kern0pt}\isavar{trmTypeBool}\ \isavar{a}{\isacharparenright}{\kern0pt}{\isasymrbrakk}\ {\isasymLongrightarrow}\ \isavar{entails}\ \isavar{{\isasymGamma}}\ {\isacharparenleft}{\kern0pt}\isavar{trmTypeBool}\ {\isacharparenleft}{\kern0pt}\isavar{trmNeg}\ \isavar{a}{\isacharparenright}{\kern0pt}{\isacharparenright}{\kern0pt}}%
}%
\SNIP{Hybrids-Paper-Statements:context:ga-not-allE+1-0}{%
\isakeywordONE{context}\isamarkupfalse%
\ ga{\isacharunderscore}{\kern0pt}not{\isacharunderscore}{\kern0pt}allE%
}%
\SNIP{Hybrids-Paper-Statements:thm:ir-not-allE+9-0}{%
\isakeywordONE{thm}\isamarkupfalse%
\ ir{\isacharunderscore}{\kern0pt}not{\isacharunderscore}{\kern0pt}allE%
\isanewline%
}%
\SNIP{Hybrids-Paper-Statements:thm:ir-not-allE+9-1}{%
\isa{{\isasymlbrakk}\isaconst{ga{\isacharunderscore}{\kern0pt}not{\isacharunderscore}{\kern0pt}allE}\ \isavar{entails}\ \isavar{trmNeg}\ \isavar{trmAll}\ \isavar{trmNat}{\isacharsemicolon}{\kern0pt}\ \isavar{entails}\ \isavar{{\isasymGamma}}\ {\isacharparenleft}{\kern0pt}\isavar{trmNeg}\ {\isacharparenleft}{\kern0pt}\isavar{trmAll}\ \isavar{b}{\isacharparenright}{\kern0pt}{\isacharparenright}{\kern0pt}{\isacharsemicolon}{\kern0pt}\ \isavar{entails}\ {\isacharparenleft}{\kern0pt}\isavar{trmNat}\ \isactrlbold v\isactrlsub {\isadigit{0}}\ {\isasymtriangleright}\ \isavar{trmNeg}\ \isavar{b}\ {\isasymtriangleright}\ {\isasymupharpoonleft}\isavar{{\isasymGamma}}{\isacharparenright}{\kern0pt}\ {\isacharparenleft}{\kern0pt}{\isasymupharpoonleft}\isavar{c}{\isacharparenright}{\kern0pt}{\isasymrbrakk}\ {\isasymLongrightarrow}\ \isavar{entails}\ \isavar{{\isasymGamma}}\ \isavar{c}}%
}%
\SNIP{Hybrids-Paper-Statements:context:ga-not-allI+1-0}{%
\isakeywordONE{context}\isamarkupfalse%
\ ga{\isacharunderscore}{\kern0pt}not{\isacharunderscore}{\kern0pt}allI%
}%
\SNIP{Hybrids-Paper-Statements:thm:ir-not-allI+9-0}{%
\isakeywordONE{thm}\isamarkupfalse%
\ ir{\isacharunderscore}{\kern0pt}not{\isacharunderscore}{\kern0pt}allI%
\isanewline%
}%
\SNIP{Hybrids-Paper-Statements:thm:ir-not-allI+9-1}{%
\isa{{\isasymlbrakk}\isaconst{ga{\isacharunderscore}{\kern0pt}not{\isacharunderscore}{\kern0pt}allI}\ \isavar{entails}\ \isavar{trmNeg}\ \isavar{trmAll}\ \isavar{trmNat}{\isacharsemicolon}{\kern0pt}\ \isavar{entails}\ \isavar{{\isasymGamma}}\ {\isacharparenleft}{\kern0pt}\isavar{trmNat}\ \isavar{a}{\isacharparenright}{\kern0pt}{\isacharsemicolon}{\kern0pt}\ \isavar{entails}\ {\isacharparenleft}{\kern0pt}{\isasymupharpoonleft}\isavar{{\isasymGamma}}{\isacharparenright}{\kern0pt}\ {\isacharparenleft}{\kern0pt}{\isacharbrackleft}{\kern0pt}{\isadigit{0}}{\isasymZpinj}{\isasymupharpoonleft}\isavar{a}{\isacharbrackright}{\kern0pt}\isavar{trmNeg}\ \isavar{b}{\isacharparenright}{\kern0pt}{\isasymrbrakk}\ {\isasymLongrightarrow}\ \isavar{entails}\ \isavar{{\isasymGamma}}\ {\isacharparenleft}{\kern0pt}\isavar{trmNeg}\ {\isacharparenleft}{\kern0pt}\isavar{trmAll}\ \isavar{b}{\isacharparenright}{\kern0pt}{\isacharparenright}{\kern0pt}}%
}%
\SNIP{Hybrids-Paper-Statements:context:ga-sub1+1-0}{%
\isakeywordONE{context}\isamarkupfalse%
\ ga{\isacharunderscore}{\kern0pt}sub{\isadigit{1}}%
}%
\SNIP{Hybrids-Paper-Statements:thm:ir-sub1+11-0}{%
\isakeywordONE{thm}\isamarkupfalse%
\ ir{\isacharunderscore}{\kern0pt}sub{\isadigit{1}}%
\isanewline%
}%
\SNIP{Hybrids-Paper-Statements:thm:ir-sub1+11-1}{%
\isa{{\isasymlbrakk}\isaconst{ga{\isacharunderscore}{\kern0pt}sub{\isadigit{1}}}\ \isavar{entails}\ \isavar{trmNat}{\isacharsemicolon}{\kern0pt}\ \isavar{entails}\ \isavar{{\isasymGamma}}\ \isavar{c}{\isacharsemicolon}{\kern0pt}\ \isavar{entails}\ {\isasymemptyset}\ {\isacharparenleft}{\kern0pt}\isavar{trmNat}\ \isavar{s}{\isacharparenright}{\kern0pt}{\isasymrbrakk}\ {\isasymLongrightarrow}\ \isavar{entails}\ {\isacharparenleft}{\kern0pt}{\isacharbrackleft}{\kern0pt}\isavar{v}{\isasymZpinj}\isavar{s}{\isacharbrackright}{\kern0pt}\isavar{{\isasymGamma}}{\isacharparenright}{\kern0pt}\ {\isacharparenleft}{\kern0pt}{\isacharbrackleft}{\kern0pt}\isavar{v}{\isasymZpinj}\isavar{s}{\isacharbrackright}{\kern0pt}\isavar{c}{\isacharparenright}{\kern0pt}}%
}%
\SNIP{Hybrids-Paper-Statements:context:ga-subf+1-0}{%
\isakeywordONE{context}\isamarkupfalse%
\ ga{\isacharunderscore}{\kern0pt}subf%
}%
\SNIP{Hybrids-Paper-Statements:thm:ir-subf+11-0}{%
\isakeywordONE{thm}\isamarkupfalse%
\ ir{\isacharunderscore}{\kern0pt}subf%
\isanewline%
}%
\SNIP{Hybrids-Paper-Statements:thm:ir-subf+11-1}{%
\isa{{\isasymlbrakk}\isaconst{ga{\isacharunderscore}{\kern0pt}subf}\ \isavar{entails}\ \isavar{trmNat}{\isacharsemicolon}{\kern0pt}\ \isavar{entails}\ \isavar{{\isasymGamma}}\ \isavar{c}{\isacharsemicolon}{\kern0pt}\ {\isasymforall}\isabound{i}{\isasymin}\isaconst{subf{\isacharunderscore}{\kern0pt}vdom}\ \isavar{f}{\isachardot}{\kern0pt}\ \isavar{entails}\ {\isasymemptyset}\ {\isacharparenleft}{\kern0pt}\isavar{trmNat}\ {\isacharparenleft}{\kern0pt}\isavar{f}\ \isabound{i}{\isacharparenright}{\kern0pt}{\isacharparenright}{\kern0pt}{\isasymrbrakk}\ {\isasymLongrightarrow}\ \isavar{entails}\ {\isacharparenleft}{\kern0pt}\isavar{f}\ {\isasymdownharpoonleft}\ \isavar{{\isasymGamma}}{\isacharparenright}{\kern0pt}\ {\isacharparenleft}{\kern0pt}\isavar{f}\ {\isasymdownharpoonleft}\ \isavar{c}{\isacharparenright}{\kern0pt}}%
}%
\SNIP{Hybrids-Paper-Statements:context:ca-nat-suc-ne0+1-0}{%
\isakeywordONE{context}\isamarkupfalse%
\ ca{\isacharunderscore}{\kern0pt}nat{\isacharunderscore}{\kern0pt}suc{\isacharunderscore}{\kern0pt}ne{\isadigit{0}}%
}%
\SNIP{Hybrids-Paper-Statements:thm:ir-suc-ne0+12-0}{%
\isakeywordONE{thm}\isamarkupfalse%
\ ir{\isacharunderscore}{\kern0pt}suc{\isacharunderscore}{\kern0pt}ne{\isadigit{0}}%
\isanewline%
}%
\SNIP{Hybrids-Paper-Statements:thm:ir-suc-ne0+12-1}{%
\isa{\isaconst{ca{\isacharunderscore}{\kern0pt}nat{\isacharunderscore}{\kern0pt}suc{\isacharunderscore}{\kern0pt}ne{\isadigit{0}}}\ \isavar{entails}\ \isavar{trmNe}\ \isavar{trm{\isadigit{0}}{\isachardot}{\kern0pt}{\isadigit{0}}}\ \isavar{trmSuc}\ {\isasymLongrightarrow}\ \isavar{entails}\ \isavar{{\isasymGamma}}\ {\isacharparenleft}{\kern0pt}\isavar{trmNe}\ {\isacharparenleft}{\kern0pt}\isavar{trmSuc}\ \isavar{a}{\isacharparenright}{\kern0pt}\ \isavar{trm{\isadigit{0}}{\isachardot}{\kern0pt}{\isadigit{0}}}{\isacharparenright}{\kern0pt}}%
}%
\SNIP{Hybrids-Paper-Statements:context:ga-nat-suc-ne0+1-0}{%
\isakeywordONE{context}\isamarkupfalse%
\ ga{\isacharunderscore}{\kern0pt}nat{\isacharunderscore}{\kern0pt}suc{\isacharunderscore}{\kern0pt}ne{\isadigit{0}}%
}%
\SNIP{Hybrids-Paper-Statements:thm:ir-suc-ne0+13-0}{%
\isakeywordONE{thm}\isamarkupfalse%
\ ir{\isacharunderscore}{\kern0pt}suc{\isacharunderscore}{\kern0pt}ne{\isadigit{0}}%
\isanewline%
}%
\SNIP{Hybrids-Paper-Statements:thm:ir-suc-ne0+13-1}{%
\isa{{\isasymlbrakk}\isaconst{ga{\isacharunderscore}{\kern0pt}nat{\isacharunderscore}{\kern0pt}suc{\isacharunderscore}{\kern0pt}ne{\isadigit{0}}}\ \isavar{entails}\ \isavar{trm{\isadigit{0}}{\isachardot}{\kern0pt}{\isadigit{0}}}\ \isavar{trmSuc}\ \isavar{trmNat}\ \isavar{trmNe}{\isacharsemicolon}{\kern0pt}\ \isavar{entails}\ \isavar{{\isasymGamma}}\ {\isacharparenleft}{\kern0pt}\isavar{trmNat}\ \isavar{a}{\isacharparenright}{\kern0pt}{\isasymrbrakk}\ {\isasymLongrightarrow}\ \isavar{entails}\ \isavar{{\isasymGamma}}\ {\isacharparenleft}{\kern0pt}\isavar{trmNe}\ {\isacharparenleft}{\kern0pt}\isavar{trmSuc}\ \isavar{a}{\isacharparenright}{\kern0pt}\ \isavar{trm{\isadigit{0}}{\isachardot}{\kern0pt}{\isadigit{0}}}{\isacharparenright}{\kern0pt}}%
}%
\SNIP{Hybrids-Paper-Statements:context:nat-axioms-rules+1-0}{%
\isakeywordONE{context}\isamarkupfalse%
\ nat{\isacharunderscore}{\kern0pt}axioms{\isacharunderscore}{\kern0pt}rules%
}%
\SNIP{Hybrids-Paper-Statements:thm:ir-suc-ne0+14-0}{%
\isakeywordONE{thm}\isamarkupfalse%
\ ir{\isacharunderscore}{\kern0pt}suc{\isacharunderscore}{\kern0pt}ne{\isadigit{0}}%
\isanewline%
}%
\SNIP{Hybrids-Paper-Statements:thm:ir-suc-ne0+14-1}{%
\isa{\isaconst{nat{\isacharunderscore}{\kern0pt}axioms{\isacharunderscore}{\kern0pt}rules}\ \isavar{entails}\ \isavar{trmImp}\ \isavar{trmEq}\ \isavar{trmNe}\ \isavar{trm{\isadigit{0}}{\isachardot}{\kern0pt}{\isadigit{0}}}\ \isavar{trmSuc}\ \isavar{wff}\ {\isasymLongrightarrow}\ \isavar{entails}\ \isavar{{\isasymGamma}}\ {\isacharparenleft}{\kern0pt}\isavar{trmNe}\ {\isacharparenleft}{\kern0pt}\isavar{trmSuc}\ \isavar{a}{\isacharparenright}{\kern0pt}\ \isavar{trm{\isadigit{0}}{\isachardot}{\kern0pt}{\isadigit{0}}}{\isacharparenright}{\kern0pt}}%
}%
\SNIP{Hybrids-Paper-Statements:context:pga+3-0}{%
\isakeywordONE{context}\isamarkupfalse%
\ pga%
}%
\SNIP{Hybrids-Paper-Statements:thm:ir-suc-ne0+15-0}{%
\isakeywordONE{thm}\isamarkupfalse%
\ ir{\isacharunderscore}{\kern0pt}suc{\isacharunderscore}{\kern0pt}ne{\isadigit{0}}%
\isanewline%
}%
\SNIP{Hybrids-Paper-Statements:thm:ir-suc-ne0+15-1}{%
\isa{\isavar{{\isasymGamma}}\ {\isasymturnstile}\ \isavar{a}\ \isactrlbold N\ {\isasymLongrightarrow}\ \isavar{{\isasymGamma}}\ {\isasymturnstile}\ \isactrlbold S\ \isavar{a}\ \isactrlbold {\isasymnoteq}\ \isactrlbold {\isadigit{0}}}%
}%
\SNIP{Hybrids-Paper-Statements:thm:n2pr-derives+6-0}{%
\isakeywordONE{thm}\isamarkupfalse%
\ n{\isadigit{2}}pr{\isacharunderscore}{\kern0pt}derives%
\isanewline%
}%
\SNIP{Hybrids-Paper-Statements:thm:n2pr-derives+6-1}{%
\isa{\isaconst{n{\isadigit{2}}pr}\ {\isacharparenleft}{\kern0pt}{\isasymlambda}\isabound{x}\ \isabound{y}{\isachardot}{\kern0pt}\ {\isasymlbrace}\isaconst{try{\isacharunderscore}{\kern0pt}rule}\ \isaconst{derives}\ \isabound{x}\ \isabound{y}{\isasymrbrace}{\isacharparenright}{\kern0pt}}%
}%
\SNIP{Hybrids-Paper-Statements:context:bga+1-0}{%
\isakeywordONE{context}\isamarkupfalse%
\ bga%
}%
\SNIP{Hybrids-Paper-Statements:thm:n2pr-derives+7-0}{%
\isakeywordONE{thm}\isamarkupfalse%
\ n{\isadigit{2}}pr{\isacharunderscore}{\kern0pt}derives%
\isanewline%
}%
\SNIP{Hybrids-Paper-Statements:thm:n2pr-derives+7-1}{%
\isa{\isaconst{n{\isadigit{2}}pr}\ {\isacharparenleft}{\kern0pt}{\isasymlambda}\isabound{x}\ \isabound{y}{\isachardot}{\kern0pt}\ {\isasymlbrace}\isaconst{try{\isacharunderscore}{\kern0pt}rule}\ {\isacharparenleft}{\kern0pt}\isaconst{bga{\isachardot}{\kern0pt}derives}\ \isavar{tm{\isacharunderscore}{\kern0pt}dfns}{\isacharparenright}{\kern0pt}\ \isabound{x}\ \isabound{y}{\isasymrbrace}{\isacharparenright}{\kern0pt}}%
}%
\SNIP{Hybrids-Paper-Statements:context:gmsa-xpi+1-0}{%
\isakeywordONE{context}\isamarkupfalse%
\ gmsa{\isacharunderscore}{\kern0pt}xpi%
}%
\SNIP{Hybrids-Paper-Statements:thm:s-appE+3-0}{%
\isakeywordONE{thm}\isamarkupfalse%
\ s{\isacharunderscore}{\kern0pt}appE%
\isanewline%
}%
\SNIP{Hybrids-Paper-Statements:thm:s-appE+3-1}{%
\isa{{\isasymlbrakk}\isaconst{gmsa{\isacharunderscore}{\kern0pt}xpi}\ \isavar{sC}\ \isavar{sT}\ \isavar{sTE}\ \isavar{sE}\ \isavar{sEE}\ \isavar{sExt}\ \isavar{sEmp}\ \isavar{stT}\ \isavar{stO}\ \isavar{sVr}\ \isavar{jsT}\ \isavar{jsO}\ \isavar{jV}\ \isavar{jlT}\ \isavar{jlO}\ \isavar{jiT}\ \isavar{jiO}\ \isavar{ji{\isadigit{2}}O}\ \isavar{eT}\ \isavar{eO}\ \isavar{jPi}\ \isavar{jLam}\ \isavar{jApp}\ \isavar{tPi}\ \isavar{tLam}\ \isavar{tApp}{\isacharsemicolon}{\kern0pt}\ \isavar{sE}\ \isavar{{\isasymDelta}}\ \isavar{w}\ {\isacharparenleft}{\kern0pt}\isavar{tPi}\ \isavar{X}\ \isavar{Y}{\isacharparenright}{\kern0pt}{\isacharsemicolon}{\kern0pt}\ \isavar{sE}\ \isavar{{\isasymDelta}}\ \isavar{x}\ \isavar{X}{\isacharsemicolon}{\kern0pt}\ \isavar{sT}\ \isavar{{\isasymDelta}}\ {\isacharparenleft}{\kern0pt}\isavar{stT}\ {\isacharparenleft}{\kern0pt}\isaconst{case{\isacharunderscore}{\kern0pt}nat}\ \isavar{x}\ \isavar{sVr}{\isacharparenright}{\kern0pt}\ \isavar{Y}{\isacharparenright}{\kern0pt}{\isasymrbrakk}\ {\isasymLongrightarrow}\ \isavar{sE}\ \isavar{{\isasymDelta}}\ {\isacharparenleft}{\kern0pt}\isavar{tApp}\ \isavar{w}\ \isavar{x}{\isacharparenright}{\kern0pt}\ {\isacharparenleft}{\kern0pt}\isavar{stT}\ {\isacharparenleft}{\kern0pt}\isaconst{case{\isacharunderscore}{\kern0pt}nat}\ \isavar{x}\ \isavar{sVr}{\isacharparenright}{\kern0pt}\ \isavar{Y}{\isacharparenright}{\kern0pt}}%
}%
\SNIP{Hybrids-Paper-Statements:thm:s-appEq+3-0}{%
\isakeywordONE{thm}\isamarkupfalse%
\ s{\isacharunderscore}{\kern0pt}appEq%
\isanewline%
}%
\SNIP{Hybrids-Paper-Statements:thm:s-appEq+3-1}{%
\isa{{\isasymlbrakk}\isaconst{gmsa{\isacharunderscore}{\kern0pt}xpi}\ \isavar{sC}\ \isavar{sT}\ \isavar{sTE}\ \isavar{sE}\ \isavar{sEE}\ \isavar{sExt}\ \isavar{sEmp}\ \isavar{stT}\ \isavar{stO}\ \isavar{sVr}\ \isavar{jsT}\ \isavar{jsO}\ \isavar{jV}\ \isavar{jlT}\ \isavar{jlO}\ \isavar{jiT}\ \isavar{jiO}\ \isavar{ji{\isadigit{2}}O}\ \isavar{eT}\ \isavar{eO}\ \isavar{jPi}\ \isavar{jLam}\ \isavar{jApp}\ \isavar{tPi}\ \isavar{tLam}\ \isavar{tApp}{\isacharsemicolon}{\kern0pt}\ \isavar{sEE}\ \isavar{{\isasymDelta}}\ \isavar{w}\ \isavar{w{\isacharprime}{\kern0pt}}\ {\isacharparenleft}{\kern0pt}\isavar{tPi}\ \isavar{X}\ \isavar{Y}{\isacharparenright}{\kern0pt}{\isacharsemicolon}{\kern0pt}\ \isavar{sEE}\ \isavar{{\isasymDelta}}\ \isavar{x}\ \isavar{x{\isacharprime}{\kern0pt}}\ \isavar{X}{\isacharsemicolon}{\kern0pt}\ \isavar{sT}\ \isavar{{\isasymDelta}}\ {\isacharparenleft}{\kern0pt}\isavar{stT}\ {\isacharparenleft}{\kern0pt}\isaconst{case{\isacharunderscore}{\kern0pt}nat}\ \isavar{x}\ \isavar{sVr}{\isacharparenright}{\kern0pt}\ \isavar{Y}{\isacharparenright}{\kern0pt}{\isasymrbrakk}\ {\isasymLongrightarrow}\ \isavar{sEE}\ \isavar{{\isasymDelta}}\ {\isacharparenleft}{\kern0pt}\isavar{tApp}\ \isavar{w}\ \isavar{x}{\isacharparenright}{\kern0pt}\ {\isacharparenleft}{\kern0pt}\isavar{tApp}\ \isavar{w{\isacharprime}{\kern0pt}}\ \isavar{x{\isacharprime}{\kern0pt}}{\isacharparenright}{\kern0pt}\ {\isacharparenleft}{\kern0pt}\isavar{stT}\ {\isacharparenleft}{\kern0pt}\isaconst{case{\isacharunderscore}{\kern0pt}nat}\ \isavar{x}\ \isavar{sVr}{\isacharparenright}{\kern0pt}\ \isavar{Y}{\isacharparenright}{\kern0pt}}%
}%
\SNIP{Hybrids-Paper-Statements:thm:s-beta+3-0}{%
\isakeywordONE{thm}\isamarkupfalse%
\ s{\isacharunderscore}{\kern0pt}beta%
\isanewline%
}%
\SNIP{Hybrids-Paper-Statements:thm:s-beta+3-1}{%
\isa{{\isasymlbrakk}\isaconst{gmsa{\isacharunderscore}{\kern0pt}xpi}\ \isavar{sC}\ \isavar{sT}\ \isavar{sTE}\ \isavar{sE}\ \isavar{sEE}\ \isavar{sExt}\ \isavar{sEmp}\ \isavar{stT}\ \isavar{stO}\ \isavar{sVr}\ \isavar{jsT}\ \isavar{jsO}\ \isavar{jV}\ \isavar{jlT}\ \isavar{jlO}\ \isavar{jiT}\ \isavar{jiO}\ \isavar{ji{\isadigit{2}}O}\ \isavar{eT}\ \isavar{eO}\ \isavar{jPi}\ \isavar{jLam}\ \isavar{jApp}\ \isavar{tPi}\ \isavar{tLam}\ \isavar{tApp}{\isacharsemicolon}{\kern0pt}\ \isavar{sE}\ \isavar{{\isasymDelta}}\ \isavar{x}\ \isavar{X}{\isacharsemicolon}{\kern0pt}\ \isavar{sE}\ {\isacharparenleft}{\kern0pt}\isavar{sExt}\ \isavar{X}\ \isavar{{\isasymDelta}}{\isacharparenright}{\kern0pt}\ \isavar{y}\ \isavar{Y}{\isacharsemicolon}{\kern0pt}\ \isavar{sT}\ \isavar{{\isasymDelta}}\ {\isacharparenleft}{\kern0pt}\isavar{stT}\ {\isacharparenleft}{\kern0pt}\isaconst{case{\isacharunderscore}{\kern0pt}nat}\ \isavar{x}\ \isavar{sVr}{\isacharparenright}{\kern0pt}\ \isavar{Y}{\isacharparenright}{\kern0pt}{\isasymrbrakk}\ {\isasymLongrightarrow}\ \isavar{sEE}\ \isavar{{\isasymDelta}}\ {\isacharparenleft}{\kern0pt}\isavar{tApp}\ {\isacharparenleft}{\kern0pt}\isavar{tLam}\ \isavar{X}\ \isavar{y}{\isacharparenright}{\kern0pt}\ \isavar{x}{\isacharparenright}{\kern0pt}\ {\isacharparenleft}{\kern0pt}\isavar{stO}\ {\isacharparenleft}{\kern0pt}\isaconst{case{\isacharunderscore}{\kern0pt}nat}\ \isavar{x}\ \isavar{sVr}{\isacharparenright}{\kern0pt}\ \isavar{y}{\isacharparenright}{\kern0pt}\ {\isacharparenleft}{\kern0pt}\isavar{stT}\ {\isacharparenleft}{\kern0pt}\isaconst{case{\isacharunderscore}{\kern0pt}nat}\ \isavar{x}\ \isavar{sVr}{\isacharparenright}{\kern0pt}\ \isavar{Y}{\isacharparenright}{\kern0pt}}%
}%
\SNIP{Hybrids-Paper-Statements:setup:c8ca30e4bbd94eae+3-0-0}{%
hps{\isacharunderscore}{\kern0pt}prefer\ {\isacharbrackleft}{\kern0pt}{\isachardoublequote}{\kern0pt}gma{\isacharunderscore}{\kern0pt}ex{\isacharunderscore}{\kern0pt}A{\isadigit{0}}{\isachardoublequote}{\kern0pt}{\isacharcomma}{\kern0pt}\ {\isachardoublequote}{\kern0pt}gpg{\isacharunderscore}{\kern0pt}ctl{\isacharunderscore}{\kern0pt}idf{\isachardoublequote}{\kern0pt}{\isacharcomma}{\kern0pt}\ {\isachardoublequote}{\kern0pt}gmd{\isacharunderscore}{\kern0pt}NN{\isachardoublequote}{\kern0pt}{\isacharbrackright}{\kern0pt}%
}%
\SNIP{Hybrids-Paper-Statements:setup:c8ca30e4bbd94eae+3-0}{%
\isakeywordONE{setup}\isamarkupfalse%
\ {\Cartouche{Hybrids-Paper-Statements:setup:c8ca30e4bbd94eae+3}{0}{0}}%
\endisatagML
{\isafoldML}%
\isadelimML%
}%
\SNIP{Hybrids-Paper-Statements:context:rga+19-0}{%
\isakeywordONE{context}\isamarkupfalse%
\ rga%
}%
\SNIP{Hybrids-Paper-Statements:thm:fgw-D-dom-all+1-0}{%
\isakeywordONE{thm}\isamarkupfalse%
\ fgw{\isacharunderscore}{\kern0pt}D{\isacharunderscore}{\kern0pt}dom{\isacharunderscore}{\kern0pt}all%
\isanewline%
}%
\SNIP{Hybrids-Paper-Statements:thm:fgw-D-dom-all+1-1}{%
\isa{{\isasymexists}\isabound{m{\isadigit{0}}}{\isachardot}{\kern0pt}\ {\isasymforall}\isabound{m}{\isasymge}\isabound{m{\isadigit{0}}}{\isachardot}{\kern0pt}\ \isaconst{fgwF}\ \isavar{{\isasymalpha}}\ \isabound{m}\ {\isacharless}{\kern0pt}\ \isaconst{fgwD}\ \isabound{m}}%
}%
\SNIP{Hybrids-Paper-Statements:thm:fgw-class+1-0}{%
\isakeywordONE{thm}\isamarkupfalse%
\ fgw{\isacharunderscore}{\kern0pt}class%
\isanewline%
}%
\SNIP{Hybrids-Paper-Statements:thm:fgw-class+1-1}{%
\isa{{\isacharparenleft}{\kern0pt}{\isasymforall}\isabound{{\isasymphi}}{\isachardot}{\kern0pt}\ \isaconst{fgwTot}\ \isabound{{\isasymphi}}\ {\isasymlongrightarrow}\ {\isacharparenleft}{\kern0pt}{\isasymexists}\isabound{{\isasymalpha}}{\isachardot}{\kern0pt}\ \isaconst{veb{\isacharunderscore}{\kern0pt}valid}\ \isabound{{\isasymalpha}}\ {\isasymand}\ \isaconst{veb{\isacharunderscore}{\kern0pt}lt}\ \isabound{{\isasymalpha}}\ \isaconst{vWW}\ {\isasymand}\ {\isacharparenleft}{\kern0pt}{\isasymforall}\isabound{m}{\isachardot}{\kern0pt}\ \isabound{{\isasymphi}}\ \isabound{m}\ {\isasymle}\ \isaconst{fgwF}\ \isabound{{\isasymalpha}}\ \isabound{m}{\isacharparenright}{\kern0pt}{\isacharparenright}{\kern0pt}{\isacharparenright}{\kern0pt}\ {\isasymand}\ {\isacharparenleft}{\kern0pt}{\isasymforall}\isabound{{\isasymalpha}}{\isachardot}{\kern0pt}\ \isaconst{veb{\isacharunderscore}{\kern0pt}valid}\ \isabound{{\isasymalpha}}\ {\isasymlongrightarrow}\ \isaconst{veb{\isacharunderscore}{\kern0pt}lt}\ \isabound{{\isasymalpha}}\ \isaconst{vWW}\ {\isasymlongrightarrow}\ \isaconst{fgwTot}\ {\isacharparenleft}{\kern0pt}\isaconst{fgwF}\ \isabound{{\isasymalpha}}{\isacharparenright}{\kern0pt}{\isacharparenright}{\kern0pt}}%
}%
\SNIP{Hybrids-Paper-Statements:thm:fgw-tot-bound+1-0}{%
\isakeywordONE{thm}\isamarkupfalse%
\ fgw{\isacharunderscore}{\kern0pt}tot{\isacharunderscore}{\kern0pt}bound%
\isanewline%
}%
\SNIP{Hybrids-Paper-Statements:thm:fgw-tot-bound+1-1}{%
\isa{{\isasymlbrakk}\isaconst{Syntax{\isacharunderscore}{\kern0pt}Term{\isachardot}{\kern0pt}closed}\ \isavar{f}{\isacharsemicolon}{\kern0pt}\ {\isasymemptyset}\ {\isasymturnstile}\ \isactrlbold A\ \isactrlbold {\isasymcdot}\ {\isacharparenleft}{\kern0pt}\isactrlbold {\isasymlambda}{\isacharparenleft}{\kern0pt}\isavar{f}\ \isactrlbold {\isasymcdot}\ \isactrlbold v\isactrlsub {\isadigit{0}}\ \isactrlbold N{\isacharparenright}{\kern0pt}{\isacharparenright}{\kern0pt}{\isasymrbrakk}\ {\isasymLongrightarrow}\ {\isasymexists}\isabound{{\isasymalpha}}{\isachardot}{\kern0pt}\ \isaconst{veb{\isacharunderscore}{\kern0pt}valid}\ \isabound{{\isasymalpha}}\ {\isasymand}\ \isaconst{veb{\isacharunderscore}{\kern0pt}lt}\ \isabound{{\isasymalpha}}\ \isaconst{vWW}\ {\isasymand}\ {\isacharparenleft}{\kern0pt}{\isasymforall}\isabound{m}{\isachardot}{\kern0pt}\ {\isasymexists}\isabound{v}{\isachardot}{\kern0pt}\ \isaconst{omv}\ {\isacharparenleft}{\kern0pt}\isavar{f}\ \isactrlbold {\isasymcdot}\ {\isacharparenleft}{\kern0pt}\isactrlbold n\isabound{m}{\isacharparenright}{\kern0pt}{\isacharparenright}{\kern0pt}\ \isabound{v}\ {\isasymand}\ \isabound{v}\ {\isasymle}\ \isaconst{fgwF}\ \isabound{{\isasymalpha}}\ \isabound{m}{\isacharparenright}{\kern0pt}}%
}%
\SNIP{Hybrids-Paper-Statements:setup:8aee8f4e5871446c+6-0-0}{%
hps{\isacharunderscore}{\kern0pt}prefer\ {\isacharbrackleft}{\kern0pt}{\isachardoublequote}{\kern0pt}gma{\isacharunderscore}{\kern0pt}ex{\isacharunderscore}{\kern0pt}A{\isadigit{0}}{\isachardoublequote}{\kern0pt}{\isacharcomma}{\kern0pt}\ {\isachardoublequote}{\kern0pt}gpg{\isacharunderscore}{\kern0pt}ctl{\isacharunderscore}{\kern0pt}idf{\isachardoublequote}{\kern0pt}{\isacharcomma}{\kern0pt}\ {\isachardoublequote}{\kern0pt}gpg{\isacharunderscore}{\kern0pt}ctl{\isacharunderscore}{\kern0pt}PiNN{\isachardoublequote}{\kern0pt}{\isacharbrackright}{\kern0pt}%
}%
\SNIP{Hybrids-Paper-Statements:setup:8aee8f4e5871446c+6-0}{%
\isakeywordONE{setup}\isamarkupfalse%
\ {\Cartouche{Hybrids-Paper-Statements:setup:8aee8f4e5871446c+6}{0}{0}}%
\endisatagML
{\isafoldML}%
\isadelimML%
}%
\SNIP{Hybrids-Paper-Statements:context:zf-model-core+1-0}{%
\isakeywordONE{context}\isamarkupfalse%
\ zf{\isacharunderscore}{\kern0pt}model{\isacharunderscore}{\kern0pt}core%
}%
\SNIP{Hybrids-Paper-Statements:thm:zqc-ext-def+1-0}{%
\isakeywordONE{thm}\isamarkupfalse%
\ zqc{\isacharunderscore}{\kern0pt}ext{\isacharunderscore}{\kern0pt}def%
\isanewline%
}%
\SNIP{Hybrids-Paper-Statements:thm:zqc-ext-def+1-1}{%
\isa{\isaconst{zf{\isacharunderscore}{\kern0pt}model{\isacharunderscore}{\kern0pt}core}\ \isavar{mem}\ \isavar{memp}\ \isavar{mpair}\ \isavar{muni}\ \isavar{mpow}\ \isavar{mrep}\ \isavar{msep}\ \isavar{mch}\ {\isasymLongrightarrow}\ \isaconst{zf{\isacharunderscore}{\kern0pt}model{\isacharunderscore}{\kern0pt}core{\isachardot}{\kern0pt}zqc{\isacharunderscore}{\kern0pt}ext}\ \isavar{mem}\ \isavar{x}\ {\isasymequiv}\ {\isacharbraceleft}{\kern0pt}\isabound{y}{\isachardot}{\kern0pt}\ \isavar{mem}\ \isabound{y}\ \isavar{x}{\isacharbraceright}{\kern0pt}}%
}%
\SNIP{Hybrids-Paper-Statements:thm:zqc-ord-def+1-0}{%
\isakeywordONE{thm}\isamarkupfalse%
\ zqc{\isacharunderscore}{\kern0pt}ord{\isacharunderscore}{\kern0pt}def%
\isanewline%
}%
\SNIP{Hybrids-Paper-Statements:thm:zqc-ord-def+1-1}{%
\isa{\isaconst{zf{\isacharunderscore}{\kern0pt}model{\isacharunderscore}{\kern0pt}core}\ \isavar{mem}\ \isavar{memp}\ \isavar{mpair}\ \isavar{muni}\ \isavar{mpow}\ \isavar{mrep}\ \isavar{msep}\ \isavar{mch}\ {\isasymLongrightarrow}\ \isaconst{zf{\isacharunderscore}{\kern0pt}model{\isacharunderscore}{\kern0pt}core{\isachardot}{\kern0pt}zqc{\isacharunderscore}{\kern0pt}ord}\ \isavar{mem}\ \isavar{x}\ {\isasymequiv}\ \isaconst{zf{\isacharunderscore}{\kern0pt}model{\isacharunderscore}{\kern0pt}core{\isachardot}{\kern0pt}zqc{\isacharunderscore}{\kern0pt}trans}\ \isavar{mem}\ \isavar{x}\ {\isasymand}\ {\isacharparenleft}{\kern0pt}{\isasymforall}\isabound{y}{\isachardot}{\kern0pt}\ \isavar{mem}\ \isabound{y}\ \isavar{x}\ {\isasymlongrightarrow}\ \isaconst{zf{\isacharunderscore}{\kern0pt}model{\isacharunderscore}{\kern0pt}core{\isachardot}{\kern0pt}zqc{\isacharunderscore}{\kern0pt}trans}\ \isavar{mem}\ \isabound{y}{\isacharparenright}{\kern0pt}}%
}%
\SNIP{Hybrids-Paper-Statements:thm:zqc-le-def+1-0}{%
\isakeywordONE{thm}\isamarkupfalse%
\ zqc{\isacharunderscore}{\kern0pt}le{\isacharunderscore}{\kern0pt}def%
\isanewline%
}%
\SNIP{Hybrids-Paper-Statements:thm:zqc-le-def+1-1}{%
\isa{\isaconst{zf{\isacharunderscore}{\kern0pt}model{\isacharunderscore}{\kern0pt}core}\ \isavar{mem}\ \isavar{memp}\ \isavar{mpair}\ \isavar{muni}\ \isavar{mpow}\ \isavar{mrep}\ \isavar{msep}\ \isavar{mch}\ {\isasymLongrightarrow}\ \isaconst{zf{\isacharunderscore}{\kern0pt}model{\isacharunderscore}{\kern0pt}core{\isachardot}{\kern0pt}zqc{\isacharunderscore}{\kern0pt}le}\ \isavar{mem}\ {\isasymequiv}\ {\isacharbraceleft}{\kern0pt}{\isacharparenleft}{\kern0pt}\isabound{a}{\isacharcomma}{\kern0pt}\ \isabound{b}{\isacharparenright}{\kern0pt}{\isachardot}{\kern0pt}\ \isaconst{zf{\isacharunderscore}{\kern0pt}model{\isacharunderscore}{\kern0pt}core{\isachardot}{\kern0pt}zqc{\isacharunderscore}{\kern0pt}ord}\ \isavar{mem}\ \isabound{a}\ {\isasymand}\ \isaconst{zf{\isacharunderscore}{\kern0pt}model{\isacharunderscore}{\kern0pt}core{\isachardot}{\kern0pt}zqc{\isacharunderscore}{\kern0pt}ord}\ \isavar{mem}\ \isabound{b}\ {\isasymand}\ {\isacharparenleft}{\kern0pt}\isavar{mem}\ \isabound{a}\ \isabound{b}\ {\isasymor}\ \isabound{a}\ {\isacharequal}{\kern0pt}\ \isabound{b}{\isacharparenright}{\kern0pt}{\isacharbraceright}{\kern0pt}}%
}%
\SNIP{Hybrids-Paper-Statements:thm:zqc-suc-def+1-0}{%
\isakeywordONE{thm}\isamarkupfalse%
\ zqc{\isacharunderscore}{\kern0pt}suc{\isacharunderscore}{\kern0pt}def%
\isanewline%
}%
\SNIP{Hybrids-Paper-Statements:thm:zqc-suc-def+1-1}{%
\isa{\isaconst{zf{\isacharunderscore}{\kern0pt}model{\isacharunderscore}{\kern0pt}core}\ \isavar{mem}\ \isavar{memp}\ \isavar{mpair}\ \isavar{muni}\ \isavar{mpow}\ \isavar{mrep}\ \isavar{msep}\ \isavar{mch}\ {\isasymLongrightarrow}\ \isaconst{zf{\isacharunderscore}{\kern0pt}model{\isacharunderscore}{\kern0pt}core{\isachardot}{\kern0pt}zqc{\isacharunderscore}{\kern0pt}suc}\ \isavar{mpair}\ \isavar{muni}\ \isavar{a}\ {\isasymequiv}\ \isavar{muni}\ {\isacharparenleft}{\kern0pt}\isavar{mpair}\ \isavar{a}\ {\isacharparenleft}{\kern0pt}\isavar{mpair}\ \isavar{a}\ \isavar{a}{\isacharparenright}{\kern0pt}{\isacharparenright}{\kern0pt}}%
}%
\SNIP{Hybrids-Paper-Statements:thm:zqc-rk-eq+1-0}{%
\isakeywordONE{thm}\isamarkupfalse%
\ zqc{\isacharunderscore}{\kern0pt}rk{\isacharunderscore}{\kern0pt}eq%
\isanewline%
}%
\SNIP{Hybrids-Paper-Statements:thm:zqc-rk-eq+1-1}{%
\isa{\isaconst{zf{\isacharunderscore}{\kern0pt}model{\isacharunderscore}{\kern0pt}core}\ \isavar{mem}\ \isavar{memp}\ \isavar{mpair}\ \isavar{muni}\ \isavar{mpow}\ \isavar{mrep}\ \isavar{msep}\ \isavar{mch}\ {\isasymLongrightarrow}\ \isaconst{zf{\isacharunderscore}{\kern0pt}model{\isacharunderscore}{\kern0pt}core{\isachardot}{\kern0pt}zqc{\isacharunderscore}{\kern0pt}rk}\ \isavar{mem}\ \isavar{mpair}\ \isavar{muni}\ \isavar{mrep}\ \isavar{x}\ {\isacharequal}{\kern0pt}\ \isavar{muni}\ {\isacharparenleft}{\kern0pt}\isavar{mrep}\ \isavar{x}\ {\isacharparenleft}{\kern0pt}{\isasymlambda}\isabound{y}{\isachardot}{\kern0pt}\ \isaconst{zf{\isacharunderscore}{\kern0pt}model{\isacharunderscore}{\kern0pt}core{\isachardot}{\kern0pt}zqc{\isacharunderscore}{\kern0pt}suc}\ \isavar{mpair}\ \isavar{muni}\ {\isacharparenleft}{\kern0pt}\isaconst{zf{\isacharunderscore}{\kern0pt}model{\isacharunderscore}{\kern0pt}core{\isachardot}{\kern0pt}zqc{\isacharunderscore}{\kern0pt}rk}\ \isavar{mem}\ \isavar{mpair}\ \isavar{muni}\ \isavar{mrep}\ \isabound{y}{\isacharparenright}{\kern0pt}{\isacharparenright}{\kern0pt}{\isacharparenright}{\kern0pt}}%
}%
\SNIP{Hybrids-Paper-Statements:thm:zqc-lev-eq+1-0}{%
\isakeywordONE{thm}\isamarkupfalse%
\ zqc{\isacharunderscore}{\kern0pt}lev{\isacharunderscore}{\kern0pt}eq%
\isanewline%
}%
\SNIP{Hybrids-Paper-Statements:thm:zqc-lev-eq+1-1}{%
\isa{\isaconst{zf{\isacharunderscore}{\kern0pt}model{\isacharunderscore}{\kern0pt}core}\ \isavar{mem}\ \isavar{memp}\ \isavar{mpair}\ \isavar{muni}\ \isavar{mpow}\ \isavar{mrep}\ \isavar{msep}\ \isavar{mch}\ {\isasymLongrightarrow}\ \isaconst{zf{\isacharunderscore}{\kern0pt}model{\isacharunderscore}{\kern0pt}core{\isachardot}{\kern0pt}zqc{\isacharunderscore}{\kern0pt}lev}\ \isavar{mem}\ \isavar{muni}\ \isavar{mpow}\ \isavar{mrep}\ \isavar{a}\ {\isacharequal}{\kern0pt}\ \isavar{muni}\ {\isacharparenleft}{\kern0pt}\isavar{mrep}\ \isavar{a}\ {\isacharparenleft}{\kern0pt}{\isasymlambda}\isabound{b}{\isachardot}{\kern0pt}\ \isavar{mpow}\ {\isacharparenleft}{\kern0pt}\isaconst{zf{\isacharunderscore}{\kern0pt}model{\isacharunderscore}{\kern0pt}core{\isachardot}{\kern0pt}zqc{\isacharunderscore}{\kern0pt}lev}\ \isavar{mem}\ \isavar{muni}\ \isavar{mpow}\ \isavar{mrep}\ \isabound{b}{\isacharparenright}{\kern0pt}{\isacharparenright}{\kern0pt}{\isacharparenright}{\kern0pt}}%
}%
\SNIP{Hybrids-Paper-Statements:thm:zqc-gu-def+1-0}{%
\isakeywordONE{thm}\isamarkupfalse%
\ zqc{\isacharunderscore}{\kern0pt}gu{\isacharunderscore}{\kern0pt}def%
\isanewline%
}%
\SNIP{Hybrids-Paper-Statements:thm:zqc-gu-def+1-1}{%
\isa{\isaconst{zf{\isacharunderscore}{\kern0pt}model{\isacharunderscore}{\kern0pt}core}\ \isavar{mem}\ \isavar{memp}\ \isavar{mpair}\ \isavar{muni}\ \isavar{mpow}\ \isavar{mrep}\ \isavar{msep}\ \isavar{mch}\ {\isasymLongrightarrow}\ \isaconst{zf{\isacharunderscore}{\kern0pt}model{\isacharunderscore}{\kern0pt}core{\isachardot}{\kern0pt}zqc{\isacharunderscore}{\kern0pt}gu}\ \isavar{mem}\ \isavar{memp}\ \isavar{mpair}\ \isavar{muni}\ \isavar{mpow}\ \isavar{mrep}\ \isavar{U}\ {\isasymequiv}\ \isavar{memp}\ {\isasymin}\ \isavar{U}\ {\isasymand}\ {\isacharparenleft}{\kern0pt}{\isasymforall}\isabound{x}{\isasymin}\isavar{U}{\isachardot}{\kern0pt}\ \isaconst{zf{\isacharunderscore}{\kern0pt}model{\isacharunderscore}{\kern0pt}core{\isachardot}{\kern0pt}zqc{\isacharunderscore}{\kern0pt}ext}\ \isavar{mem}\ \isabound{x}\ {\isasymsubseteq}\ \isavar{U}{\isacharparenright}{\kern0pt}\ {\isasymand}\ {\isacharparenleft}{\kern0pt}{\isasymforall}\isabound{x}{\isasymin}\isavar{U}{\isachardot}{\kern0pt}\ {\isasymforall}\isabound{y}{\isasymin}\isavar{U}{\isachardot}{\kern0pt}\ \isavar{mpair}\ \isabound{x}\ \isabound{y}\ {\isasymin}\ \isavar{U}{\isacharparenright}{\kern0pt}\ {\isasymand}\ {\isacharparenleft}{\kern0pt}{\isasymforall}\isabound{x}{\isasymin}\isavar{U}{\isachardot}{\kern0pt}\ \isavar{muni}\ \isabound{x}\ {\isasymin}\ \isavar{U}\ {\isasymand}\ \isavar{mpow}\ \isabound{x}\ {\isasymin}\ \isavar{U}{\isacharparenright}{\kern0pt}\ {\isasymand}\ {\isacharparenleft}{\kern0pt}{\isasymforall}\isabound{x}{\isasymin}\isavar{U}{\isachardot}{\kern0pt}\ {\isasymforall}\isabound{f}{\isachardot}{\kern0pt}\ \isabound{f}\ {\isacharbackquote}{\kern0pt}\ \isaconst{zf{\isacharunderscore}{\kern0pt}model{\isacharunderscore}{\kern0pt}core{\isachardot}{\kern0pt}zqc{\isacharunderscore}{\kern0pt}ext}\ \isavar{mem}\ \isabound{x}\ {\isasymsubseteq}\ \isavar{U}\ {\isasymlongrightarrow}\ \isavar{mrep}\ \isabound{x}\ \isabound{f}\ {\isasymin}\ \isavar{U}{\isacharparenright}{\kern0pt}}%
}%
\SNIP{Hybrids-Paper-Statements:thm:zqc-ords-def+1-0}{%
\isakeywordONE{thm}\isamarkupfalse%
\ zqc{\isacharunderscore}{\kern0pt}ords{\isacharunderscore}{\kern0pt}def%
\isanewline%
}%
\SNIP{Hybrids-Paper-Statements:thm:zqc-ords-def+1-1}{%
\isa{\isaconst{zf{\isacharunderscore}{\kern0pt}model{\isacharunderscore}{\kern0pt}core}\ \isavar{mem}\ \isavar{memp}\ \isavar{mpair}\ \isavar{muni}\ \isavar{mpow}\ \isavar{mrep}\ \isavar{msep}\ \isavar{mch}\ {\isasymLongrightarrow}\ \isaconst{zf{\isacharunderscore}{\kern0pt}model{\isacharunderscore}{\kern0pt}core{\isachardot}{\kern0pt}zqc{\isacharunderscore}{\kern0pt}ords}\ \isavar{mem}\ \isavar{U}\ {\isasymequiv}\ \isavar{U}\ {\isasyminter}\ \isaconst{Field}\ {\isacharparenleft}{\kern0pt}\isaconst{zf{\isacharunderscore}{\kern0pt}model{\isacharunderscore}{\kern0pt}core{\isachardot}{\kern0pt}zqc{\isacharunderscore}{\kern0pt}le}\ \isavar{mem}{\isacharparenright}{\kern0pt}}%
}%
\SNIP{Hybrids-Paper-Statements:thm:zqc-slim-def+1-0}{%
\isakeywordONE{thm}\isamarkupfalse%
\ zqc{\isacharunderscore}{\kern0pt}slim{\isacharunderscore}{\kern0pt}def%
\isanewline%
}%
\SNIP{Hybrids-Paper-Statements:thm:zqc-slim-def+1-1}{%
\isa{\isaconst{zf{\isacharunderscore}{\kern0pt}model{\isacharunderscore}{\kern0pt}core}\ \isavar{mem}\ \isavar{memp}\ \isavar{mpair}\ \isavar{muni}\ \isavar{mpow}\ \isavar{mrep}\ \isavar{msep}\ \isavar{mch}\ {\isasymLongrightarrow}\ \isaconst{zf{\isacharunderscore}{\kern0pt}model{\isacharunderscore}{\kern0pt}core{\isachardot}{\kern0pt}zqc{\isacharunderscore}{\kern0pt}slim}\ \isavar{r}\ {\isasymequiv}\ {\isasymforall}\isabound{A}{\isachardot}{\kern0pt}\ {\isacharbar}{\kern0pt}\isabound{A}{\isacharbar}{\kern0pt}\ {\isacharless}{\kern0pt}o\ \isavar{r}\ {\isasymlongrightarrow}\ {\isacharbar}{\kern0pt}\isaconst{Pow}\ \isabound{A}{\isacharbar}{\kern0pt}\ {\isacharless}{\kern0pt}o\ \isavar{r}}%
}%
\SNIP{Hybrids-Paper-Statements:thm:zqc-inacc-def+1-0}{%
\isakeywordONE{thm}\isamarkupfalse%
\ zqc{\isacharunderscore}{\kern0pt}inacc{\isacharunderscore}{\kern0pt}def%
\isanewline%
}%
\SNIP{Hybrids-Paper-Statements:thm:zqc-inacc-def+1-1}{%
\isa{\isaconst{zf{\isacharunderscore}{\kern0pt}model{\isacharunderscore}{\kern0pt}core}\ \isavar{mem}\ \isavar{memp}\ \isavar{mpair}\ \isavar{muni}\ \isavar{mpow}\ \isavar{mrep}\ \isavar{msep}\ \isavar{mch}\ {\isasymLongrightarrow}\ \isaconst{zf{\isacharunderscore}{\kern0pt}model{\isacharunderscore}{\kern0pt}core{\isachardot}{\kern0pt}zqc{\isacharunderscore}{\kern0pt}inacc}\ \isavar{r}\ {\isasymequiv}\ \isaconst{Card{\isacharunderscore}{\kern0pt}order}\ \isavar{r}\ {\isasymand}\ \isaconst{regularCard}\ \isavar{r}\ {\isasymand}\ \isaconst{natLeq}\ {\isacharless}{\kern0pt}o\ \isavar{r}\ {\isasymand}\ \isaconst{zf{\isacharunderscore}{\kern0pt}model{\isacharunderscore}{\kern0pt}core{\isachardot}{\kern0pt}zqc{\isacharunderscore}{\kern0pt}slim}\ \isavar{r}}%
}%
\SNIP{Hybrids-Paper-Statements:thm:zqc-liminacc-def+1-0}{%
\isakeywordONE{thm}\isamarkupfalse%
\ zqc{\isacharunderscore}{\kern0pt}liminacc{\isacharunderscore}{\kern0pt}def%
\isanewline%
}%
\SNIP{Hybrids-Paper-Statements:thm:zqc-liminacc-def+1-1}{%
\isa{\isaconst{zf{\isacharunderscore}{\kern0pt}model{\isacharunderscore}{\kern0pt}core}\ \isavar{mem}\ \isavar{memp}\ \isavar{mpair}\ \isavar{muni}\ \isavar{mpow}\ \isavar{mrep}\ \isavar{msep}\ \isavar{mch}\ {\isasymLongrightarrow}\ \isaconst{zf{\isacharunderscore}{\kern0pt}model{\isacharunderscore}{\kern0pt}core{\isachardot}{\kern0pt}zqc{\isacharunderscore}{\kern0pt}liminacc}\ \isavar{r}\ {\isasymequiv}\ {\isasymforall}\isabound{a}{\isasymin}\isaconst{Field}\ \isavar{r}{\isachardot}{\kern0pt}\ {\isasymexists}\isabound{k}{\isasymin}\isaconst{Field}\ \isavar{r}{\isachardot}{\kern0pt}\ \isabound{a}\ {\isasymnoteq}\ \isabound{k}\ {\isasymand}\ {\isacharparenleft}{\kern0pt}\isabound{a}{\isacharcomma}{\kern0pt}\ \isabound{k}{\isacharparenright}{\kern0pt}\ {\isasymin}\ \isavar{r}\ {\isasymand}\ \isaconst{zf{\isacharunderscore}{\kern0pt}model{\isacharunderscore}{\kern0pt}core{\isachardot}{\kern0pt}zqc{\isacharunderscore}{\kern0pt}inacc}\ {\isacharparenleft}{\kern0pt}\isaconst{Restr}\ \isavar{r}\ {\isacharparenleft}{\kern0pt}\isaconst{underS}\ \isavar{r}\ \isabound{k}{\isacharparenright}{\kern0pt}{\isacharparenright}{\kern0pt}}%
}%
\SNIP{Hybrids-Paper-Statements:thm:zqc-slim-any+1-0}{%
\isakeywordONE{thm}\isamarkupfalse%
\ zqc{\isacharunderscore}{\kern0pt}slim{\isacharunderscore}{\kern0pt}any%
\isanewline%
}%
\SNIP{Hybrids-Paper-Statements:thm:zqc-slim-any+1-1}{%
\isa{{\isasymlbrakk}\isaconst{zf{\isacharunderscore}{\kern0pt}model{\isacharunderscore}{\kern0pt}core}\ \isavar{mem}\ \isavar{memp}\ \isavar{mpair}\ \isavar{muni}\ \isavar{mpow}\ \isavar{mrep}\ \isavar{msep}\ \isavar{mch}{\isacharsemicolon}{\kern0pt}\ \isaconst{zf{\isacharunderscore}{\kern0pt}model{\isacharunderscore}{\kern0pt}core{\isachardot}{\kern0pt}zqc{\isacharunderscore}{\kern0pt}slim}\ \isavar{r}{\isacharsemicolon}{\kern0pt}\ {\isacharbar}{\kern0pt}\isavar{B}{\isacharbar}{\kern0pt}\ {\isacharless}{\kern0pt}o\ \isavar{r}{\isasymrbrakk}\ {\isasymLongrightarrow}\ {\isacharbar}{\kern0pt}\isaconst{Pow}\ \isavar{B}{\isacharbar}{\kern0pt}\ {\isacharless}{\kern0pt}o\ \isavar{r}}%
}%
\SNIP{Hybrids-Paper-Statements:context:full-zf-model+1-0}{%
\isakeywordONE{context}\isamarkupfalse%
\ full{\isacharunderscore}{\kern0pt}zf{\isacharunderscore}{\kern0pt}model%
}%
\SNIP{Hybrids-Paper-Statements:thm:zqc-uZ-gu+1-0}{%
\isakeywordONE{thm}\isamarkupfalse%
\ zqc{\isacharunderscore}{\kern0pt}uZ{\isacharunderscore}{\kern0pt}gu%
\isanewline%
}%
\SNIP{Hybrids-Paper-Statements:thm:zqc-uZ-gu+1-1}{%
\isa{{\isasymlbrakk}\isaconst{full{\isacharunderscore}{\kern0pt}zf{\isacharunderscore}{\kern0pt}model}\ \isavar{mem}\ \isavar{memp}\ \isavar{mpair}\ \isavar{muni}\ \isavar{mpow}\ \isavar{mrep}\ \isavar{msep}\ \isavar{mch}\ \isavar{momg}{\isacharsemicolon}{\kern0pt}\ \isaconst{gzf{\isacharunderscore}{\kern0pt}frm{\isachardot}{\kern0pt}gml{\isacharunderscore}{\kern0pt}psat}\ \isavar{mem}\ {\isacharparenleft}{\kern0pt}{\isasymlambda}{\isacharunderscore}{\kern0pt}{\isachardot}{\kern0pt}\ \isavar{u}{\isacharparenright}{\kern0pt}\ \isaconst{rga{\isachardot}{\kern0pt}gml{\isacharunderscore}{\kern0pt}uZ}\ \isaconst{True}{\isasymrbrakk}\ {\isasymLongrightarrow}\ \isaconst{zf{\isacharunderscore}{\kern0pt}model{\isacharunderscore}{\kern0pt}core{\isachardot}{\kern0pt}zqc{\isacharunderscore}{\kern0pt}gu}\ \isavar{mem}\ \isavar{memp}\ \isavar{mpair}\ \isavar{muni}\ \isavar{mpow}\ \isavar{mrep}\ {\isacharparenleft}{\kern0pt}\isaconst{zf{\isacharunderscore}{\kern0pt}model{\isacharunderscore}{\kern0pt}core{\isachardot}{\kern0pt}zqc{\isacharunderscore}{\kern0pt}ext}\ \isavar{mem}\ \isavar{u}{\isacharparenright}{\kern0pt}\ {\isasymand}\ \isaconst{full{\isacharunderscore}{\kern0pt}zf{\isacharunderscore}{\kern0pt}model{\isachardot}{\kern0pt}zqc{\isacharunderscore}{\kern0pt}om}\ \isavar{memp}\ \isavar{mpair}\ \isavar{muni}\ \isavar{msep}\ \isavar{momg}\ {\isasymin}\ \isaconst{zf{\isacharunderscore}{\kern0pt}model{\isacharunderscore}{\kern0pt}core{\isachardot}{\kern0pt}zqc{\isacharunderscore}{\kern0pt}ext}\ \isavar{mem}\ \isavar{u}}%
}%
\SNIP{Hybrids-Paper-Statements:thm:zqc-full+1-0}{%
\isakeywordONE{thm}\isamarkupfalse%
\ zqc{\isacharunderscore}{\kern0pt}full%
\isanewline%
}%
\SNIP{Hybrids-Paper-Statements:thm:zqc-full+1-1}{%
\isa{\isaconst{full{\isacharunderscore}{\kern0pt}zf{\isacharunderscore}{\kern0pt}model}\ \isavar{mem}\ \isavar{memp}\ \isavar{mpair}\ \isavar{muni}\ \isavar{mpow}\ \isavar{mrep}\ \isavar{msep}\ \isavar{mch}\ \isavar{momg}\ {\isasymLongrightarrow}\ \isaconst{zf{\isacharunderscore}{\kern0pt}model{\isacharunderscore}{\kern0pt}core{\isachardot}{\kern0pt}zqc{\isacharunderscore}{\kern0pt}inacc}\ {\isacharparenleft}{\kern0pt}\isaconst{zf{\isacharunderscore}{\kern0pt}model{\isacharunderscore}{\kern0pt}core{\isachardot}{\kern0pt}zqc{\isacharunderscore}{\kern0pt}le}\ \isavar{mem}{\isacharparenright}{\kern0pt}\ {\isasymand}\ {\isacharparenleft}{\kern0pt}{\isasymforall}\isabound{x}{\isachardot}{\kern0pt}\ \isaconst{zf{\isacharunderscore}{\kern0pt}model{\isacharunderscore}{\kern0pt}core{\isachardot}{\kern0pt}zqc{\isacharunderscore}{\kern0pt}ord}\ \isavar{mem}\ {\isacharparenleft}{\kern0pt}\isaconst{zf{\isacharunderscore}{\kern0pt}model{\isacharunderscore}{\kern0pt}core{\isachardot}{\kern0pt}zqc{\isacharunderscore}{\kern0pt}rk}\ \isavar{mem}\ \isavar{mpair}\ \isavar{muni}\ \isavar{mrep}\ \isabound{x}{\isacharparenright}{\kern0pt}\ {\isasymand}\ \isavar{mem}\ \isabound{x}\ {\isacharparenleft}{\kern0pt}\isaconst{zf{\isacharunderscore}{\kern0pt}model{\isacharunderscore}{\kern0pt}core{\isachardot}{\kern0pt}zqc{\isacharunderscore}{\kern0pt}lev}\ \isavar{mem}\ \isavar{muni}\ \isavar{mpow}\ \isavar{mrep}\ {\isacharparenleft}{\kern0pt}\isaconst{zf{\isacharunderscore}{\kern0pt}model{\isacharunderscore}{\kern0pt}core{\isachardot}{\kern0pt}zqc{\isacharunderscore}{\kern0pt}suc}\ \isavar{mpair}\ \isavar{muni}\ {\isacharparenleft}{\kern0pt}\isaconst{zf{\isacharunderscore}{\kern0pt}model{\isacharunderscore}{\kern0pt}core{\isachardot}{\kern0pt}zqc{\isacharunderscore}{\kern0pt}rk}\ \isavar{mem}\ \isavar{mpair}\ \isavar{muni}\ \isavar{mrep}\ \isabound{x}{\isacharparenright}{\kern0pt}{\isacharparenright}{\kern0pt}{\isacharparenright}{\kern0pt}{\isacharparenright}{\kern0pt}\ {\isasymand}\ {\isacharparenleft}{\kern0pt}{\isasymforall}\isabound{a}{\isachardot}{\kern0pt}\ \isaconst{zf{\isacharunderscore}{\kern0pt}model{\isacharunderscore}{\kern0pt}core{\isachardot}{\kern0pt}zqc{\isacharunderscore}{\kern0pt}ord}\ \isavar{mem}\ \isabound{a}\ {\isasymlongrightarrow}\ \isaconst{bij{\isacharunderscore}{\kern0pt}betw}\ {\isacharparenleft}{\kern0pt}\isaconst{zf{\isacharunderscore}{\kern0pt}model{\isacharunderscore}{\kern0pt}core{\isachardot}{\kern0pt}zqc{\isacharunderscore}{\kern0pt}ext}\ \isavar{mem}{\isacharparenright}{\kern0pt}\ {\isacharparenleft}{\kern0pt}\isaconst{zf{\isacharunderscore}{\kern0pt}model{\isacharunderscore}{\kern0pt}core{\isachardot}{\kern0pt}zqc{\isacharunderscore}{\kern0pt}ext}\ \isavar{mem}\ {\isacharparenleft}{\kern0pt}\isaconst{zf{\isacharunderscore}{\kern0pt}model{\isacharunderscore}{\kern0pt}core{\isachardot}{\kern0pt}zqc{\isacharunderscore}{\kern0pt}lev}\ \isavar{mem}\ \isavar{muni}\ \isavar{mpow}\ \isavar{mrep}\ {\isacharparenleft}{\kern0pt}\isaconst{zf{\isacharunderscore}{\kern0pt}model{\isacharunderscore}{\kern0pt}core{\isachardot}{\kern0pt}zqc{\isacharunderscore}{\kern0pt}suc}\ \isavar{mpair}\ \isavar{muni}\ \isabound{a}{\isacharparenright}{\kern0pt}{\isacharparenright}{\kern0pt}{\isacharparenright}{\kern0pt}\ {\isacharparenleft}{\kern0pt}\isaconst{Pow}\ {\isacharparenleft}{\kern0pt}\isaconst{zf{\isacharunderscore}{\kern0pt}model{\isacharunderscore}{\kern0pt}core{\isachardot}{\kern0pt}zqc{\isacharunderscore}{\kern0pt}ext}\ \isavar{mem}\ {\isacharparenleft}{\kern0pt}\isaconst{zf{\isacharunderscore}{\kern0pt}model{\isacharunderscore}{\kern0pt}core{\isachardot}{\kern0pt}zqc{\isacharunderscore}{\kern0pt}lev}\ \isavar{mem}\ \isavar{muni}\ \isavar{mpow}\ \isavar{mrep}\ \isabound{a}{\isacharparenright}{\kern0pt}{\isacharparenright}{\kern0pt}{\isacharparenright}{\kern0pt}{\isacharparenright}{\kern0pt}\ {\isasymand}\ {\isacharparenleft}{\kern0pt}{\isasymforall}\isabound{a}{\isachardot}{\kern0pt}\ \isaconst{zf{\isacharunderscore}{\kern0pt}model{\isacharunderscore}{\kern0pt}core{\isachardot}{\kern0pt}zqc{\isacharunderscore}{\kern0pt}ord}\ \isavar{mem}\ \isabound{a}\ {\isasymlongrightarrow}\ \isaconst{zf{\isacharunderscore}{\kern0pt}model{\isacharunderscore}{\kern0pt}core{\isachardot}{\kern0pt}zqc{\isacharunderscore}{\kern0pt}ext}\ \isavar{mem}\ {\isacharparenleft}{\kern0pt}\isaconst{zf{\isacharunderscore}{\kern0pt}model{\isacharunderscore}{\kern0pt}core{\isachardot}{\kern0pt}zqc{\isacharunderscore}{\kern0pt}lev}\ \isavar{mem}\ \isavar{muni}\ \isavar{mpow}\ \isavar{mrep}\ \isabound{a}{\isacharparenright}{\kern0pt}\ {\isacharequal}{\kern0pt}\ {\isacharbraceleft}{\kern0pt}\isabound{x}{\isachardot}{\kern0pt}\ \isavar{mem}\ {\isacharparenleft}{\kern0pt}\isaconst{zf{\isacharunderscore}{\kern0pt}model{\isacharunderscore}{\kern0pt}core{\isachardot}{\kern0pt}zqc{\isacharunderscore}{\kern0pt}rk}\ \isavar{mem}\ \isavar{mpair}\ \isavar{muni}\ \isavar{mrep}\ \isabound{x}{\isacharparenright}{\kern0pt}\ \isabound{a}{\isacharbraceright}{\kern0pt}{\isacharparenright}{\kern0pt}}%
}%
\SNIP{Hybrids-Paper-Statements:thm:zqc-full-slim+1-0}{%
\isakeywordONE{thm}\isamarkupfalse%
\ zqc{\isacharunderscore}{\kern0pt}full{\isacharunderscore}{\kern0pt}slim%
\isanewline%
}%
\SNIP{Hybrids-Paper-Statements:thm:zqc-full-slim+1-1}{%
\isa{{\isasymlbrakk}\isaconst{full{\isacharunderscore}{\kern0pt}zf{\isacharunderscore}{\kern0pt}model}\ \isavar{mem}\ \isavar{memp}\ \isavar{mpair}\ \isavar{muni}\ \isavar{mpow}\ \isavar{mrep}\ \isavar{msep}\ \isavar{mch}\ \isavar{momg}{\isacharsemicolon}{\kern0pt}\ {\isacharbar}{\kern0pt}\isavar{B}{\isacharbar}{\kern0pt}\ {\isacharless}{\kern0pt}o\ \isaconst{zf{\isacharunderscore}{\kern0pt}model{\isacharunderscore}{\kern0pt}core{\isachardot}{\kern0pt}zqc{\isacharunderscore}{\kern0pt}le}\ \isavar{mem}{\isasymrbrakk}\ {\isasymLongrightarrow}\ {\isacharbar}{\kern0pt}\isaconst{Pow}\ \isavar{B}{\isacharbar}{\kern0pt}\ {\isacharless}{\kern0pt}o\ \isaconst{zf{\isacharunderscore}{\kern0pt}model{\isacharunderscore}{\kern0pt}core{\isachardot}{\kern0pt}zqc{\isacharunderscore}{\kern0pt}le}\ \isavar{mem}}%
}%
\SNIP{Hybrids-Paper-Statements:thm:zqc-universe+1-0}{%
\isakeywordONE{thm}\isamarkupfalse%
\ zqc{\isacharunderscore}{\kern0pt}universe%
\isanewline%
}%
\SNIP{Hybrids-Paper-Statements:thm:zqc-universe+1-1}{%
\isa{{\isasymlbrakk}\isaconst{full{\isacharunderscore}{\kern0pt}zf{\isacharunderscore}{\kern0pt}model}\ \isavar{mem}\ \isavar{memp}\ \isavar{mpair}\ \isavar{muni}\ \isavar{mpow}\ \isavar{mrep}\ \isavar{msep}\ \isavar{mch}\ \isavar{momg}{\isacharsemicolon}{\kern0pt}\ \isaconst{gzf{\isacharunderscore}{\kern0pt}frm{\isachardot}{\kern0pt}gml{\isacharunderscore}{\kern0pt}psat}\ \isavar{mem}\ {\isacharparenleft}{\kern0pt}{\isasymlambda}{\isacharunderscore}{\kern0pt}{\isachardot}{\kern0pt}\ \isavar{u}{\isacharparenright}{\kern0pt}\ \isaconst{rga{\isachardot}{\kern0pt}gml{\isacharunderscore}{\kern0pt}uZ}\ \isaconst{True}{\isasymrbrakk}\ {\isasymLongrightarrow}\ {\isasymexists}\isabound{k}{\isachardot}{\kern0pt}\ \isaconst{zf{\isacharunderscore}{\kern0pt}model{\isacharunderscore}{\kern0pt}core{\isachardot}{\kern0pt}zqc{\isacharunderscore}{\kern0pt}ord}\ \isavar{mem}\ \isabound{k}\ {\isasymand}\ \isaconst{zf{\isacharunderscore}{\kern0pt}model{\isacharunderscore}{\kern0pt}core{\isachardot}{\kern0pt}zqc{\isacharunderscore}{\kern0pt}ext}\ \isavar{mem}\ \isavar{u}\ {\isacharequal}{\kern0pt}\ \isaconst{zf{\isacharunderscore}{\kern0pt}model{\isacharunderscore}{\kern0pt}core{\isachardot}{\kern0pt}zqc{\isacharunderscore}{\kern0pt}ext}\ \isavar{mem}\ {\isacharparenleft}{\kern0pt}\isaconst{zf{\isacharunderscore}{\kern0pt}model{\isacharunderscore}{\kern0pt}core{\isachardot}{\kern0pt}zqc{\isacharunderscore}{\kern0pt}lev}\ \isavar{mem}\ \isavar{muni}\ \isavar{mpow}\ \isavar{mrep}\ \isabound{k}{\isacharparenright}{\kern0pt}\ {\isasymand}\ \isaconst{zf{\isacharunderscore}{\kern0pt}model{\isacharunderscore}{\kern0pt}core{\isachardot}{\kern0pt}zqc{\isacharunderscore}{\kern0pt}inacc}\ {\isacharparenleft}{\kern0pt}\isaconst{Restr}\ {\isacharparenleft}{\kern0pt}\isaconst{zf{\isacharunderscore}{\kern0pt}model{\isacharunderscore}{\kern0pt}core{\isachardot}{\kern0pt}zqc{\isacharunderscore}{\kern0pt}le}\ \isavar{mem}{\isacharparenright}{\kern0pt}\ {\isacharparenleft}{\kern0pt}\isaconst{zf{\isacharunderscore}{\kern0pt}model{\isacharunderscore}{\kern0pt}core{\isachardot}{\kern0pt}zqc{\isacharunderscore}{\kern0pt}ext}\ \isavar{mem}\ \isabound{k}{\isacharparenright}{\kern0pt}{\isacharparenright}{\kern0pt}}%
}%
\SNIP{Hybrids-Paper-Statements:thm:zqc-axA-levels+1-0}{%
\isakeywordONE{thm}\isamarkupfalse%
\ zqc{\isacharunderscore}{\kern0pt}axA{\isacharunderscore}{\kern0pt}levels%
\isanewline%
}%
\SNIP{Hybrids-Paper-Statements:thm:zqc-axA-levels+1-1}{%
\isa{{\isasymlbrakk}\isaconst{full{\isacharunderscore}{\kern0pt}zf{\isacharunderscore}{\kern0pt}model}\ \isavar{mem}\ \isavar{memp}\ \isavar{mpair}\ \isavar{muni}\ \isavar{mpow}\ \isavar{mrep}\ \isavar{msep}\ \isavar{mch}\ \isavar{momg}{\isacharsemicolon}{\kern0pt}\ \isaconst{gtg{\isacharunderscore}{\kern0pt}axA}\ \isavar{mem}{\isacharsemicolon}{\kern0pt}\ \isaconst{zf{\isacharunderscore}{\kern0pt}model{\isacharunderscore}{\kern0pt}core{\isachardot}{\kern0pt}zqc{\isacharunderscore}{\kern0pt}ord}\ \isavar{mem}\ \isavar{a}{\isasymrbrakk}\ {\isasymLongrightarrow}\ {\isasymexists}\isabound{k}\ \isabound{u}{\isachardot}{\kern0pt}\ \isaconst{zf{\isacharunderscore}{\kern0pt}model{\isacharunderscore}{\kern0pt}core{\isachardot}{\kern0pt}zqc{\isacharunderscore}{\kern0pt}ord}\ \isavar{mem}\ \isabound{k}\ {\isasymand}\ \isavar{mem}\ \isavar{a}\ \isabound{k}\ {\isasymand}\ \isaconst{gzf{\isacharunderscore}{\kern0pt}frm{\isachardot}{\kern0pt}gml{\isacharunderscore}{\kern0pt}psat}\ \isavar{mem}\ {\isacharparenleft}{\kern0pt}{\isasymlambda}{\isacharunderscore}{\kern0pt}{\isachardot}{\kern0pt}\ \isabound{u}{\isacharparenright}{\kern0pt}\ \isaconst{rga{\isachardot}{\kern0pt}gml{\isacharunderscore}{\kern0pt}uZ}\ \isaconst{True}\ {\isasymand}\ \isaconst{zf{\isacharunderscore}{\kern0pt}model{\isacharunderscore}{\kern0pt}core{\isachardot}{\kern0pt}zqc{\isacharunderscore}{\kern0pt}ext}\ \isavar{mem}\ \isabound{u}\ {\isacharequal}{\kern0pt}\ \isaconst{zf{\isacharunderscore}{\kern0pt}model{\isacharunderscore}{\kern0pt}core{\isachardot}{\kern0pt}zqc{\isacharunderscore}{\kern0pt}ext}\ \isavar{mem}\ {\isacharparenleft}{\kern0pt}\isaconst{zf{\isacharunderscore}{\kern0pt}model{\isacharunderscore}{\kern0pt}core{\isachardot}{\kern0pt}zqc{\isacharunderscore}{\kern0pt}lev}\ \isavar{mem}\ \isavar{muni}\ \isavar{mpow}\ \isavar{mrep}\ \isabound{k}{\isacharparenright}{\kern0pt}\ {\isasymand}\ \isaconst{zf{\isacharunderscore}{\kern0pt}model{\isacharunderscore}{\kern0pt}core{\isachardot}{\kern0pt}zqc{\isacharunderscore}{\kern0pt}inacc}\ {\isacharparenleft}{\kern0pt}\isaconst{Restr}\ {\isacharparenleft}{\kern0pt}\isaconst{zf{\isacharunderscore}{\kern0pt}model{\isacharunderscore}{\kern0pt}core{\isachardot}{\kern0pt}zqc{\isacharunderscore}{\kern0pt}le}\ \isavar{mem}{\isacharparenright}{\kern0pt}\ {\isacharparenleft}{\kern0pt}\isaconst{zf{\isacharunderscore}{\kern0pt}model{\isacharunderscore}{\kern0pt}core{\isachardot}{\kern0pt}zqc{\isacharunderscore}{\kern0pt}ext}\ \isavar{mem}\ \isabound{k}{\isacharparenright}{\kern0pt}{\isacharparenright}{\kern0pt}}%
}%
\SNIP{Hybrids-Paper-Statements:thm:zqc-axA+1-0}{%
\isakeywordONE{thm}\isamarkupfalse%
\ zqc{\isacharunderscore}{\kern0pt}axA%
\isanewline%
}%
\SNIP{Hybrids-Paper-Statements:thm:zqc-axA+1-1}{%
\isa{{\isasymlbrakk}\isaconst{full{\isacharunderscore}{\kern0pt}zf{\isacharunderscore}{\kern0pt}model}\ \isavar{mem}\ \isavar{memp}\ \isavar{mpair}\ \isavar{muni}\ \isavar{mpow}\ \isavar{mrep}\ \isavar{msep}\ \isavar{mch}\ \isavar{momg}{\isacharsemicolon}{\kern0pt}\ \isaconst{gtg{\isacharunderscore}{\kern0pt}axA}\ \isavar{mem}{\isasymrbrakk}\ {\isasymLongrightarrow}\ \isaconst{zf{\isacharunderscore}{\kern0pt}model{\isacharunderscore}{\kern0pt}core{\isachardot}{\kern0pt}zqc{\isacharunderscore}{\kern0pt}inacc}\ {\isacharparenleft}{\kern0pt}\isaconst{zf{\isacharunderscore}{\kern0pt}model{\isacharunderscore}{\kern0pt}core{\isachardot}{\kern0pt}zqc{\isacharunderscore}{\kern0pt}le}\ \isavar{mem}{\isacharparenright}{\kern0pt}\ {\isasymand}\ \isaconst{zf{\isacharunderscore}{\kern0pt}model{\isacharunderscore}{\kern0pt}core{\isachardot}{\kern0pt}zqc{\isacharunderscore}{\kern0pt}liminacc}\ {\isacharparenleft}{\kern0pt}\isaconst{zf{\isacharunderscore}{\kern0pt}model{\isacharunderscore}{\kern0pt}core{\isachardot}{\kern0pt}zqc{\isacharunderscore}{\kern0pt}le}\ \isavar{mem}{\isacharparenright}{\kern0pt}}%
}%
\SNIP{Hybrids-Paper-Statements:thm:zqc-chainN+1-0}{%
\isakeywordONE{thm}\isamarkupfalse%
\ zqc{\isacharunderscore}{\kern0pt}chainN%
\isanewline%
}%
\SNIP{Hybrids-Paper-Statements:thm:zqc-chainN+1-1}{%
\isa{{\isasymlbrakk}\isaconst{full{\isacharunderscore}{\kern0pt}zf{\isacharunderscore}{\kern0pt}model}\ \isavar{mem}\ \isavar{memp}\ \isavar{mpair}\ \isavar{muni}\ \isavar{mpow}\ \isavar{mrep}\ \isavar{msep}\ \isavar{mch}\ \isavar{momg}{\isacharsemicolon}{\kern0pt}\ \isaconst{gtg{\isacharunderscore}{\kern0pt}chain}\ \isavar{mem}\ \isavar{n}{\isasymrbrakk}\ {\isasymLongrightarrow}\ {\isasymexists}\isabound{k}{\isachardot}{\kern0pt}\ {\isacharparenleft}{\kern0pt}{\isasymforall}\isabound{i}{\isacharless}{\kern0pt}\isavar{n}{\isachardot}{\kern0pt}\ \isaconst{zf{\isacharunderscore}{\kern0pt}model{\isacharunderscore}{\kern0pt}core{\isachardot}{\kern0pt}zqc{\isacharunderscore}{\kern0pt}ord}\ \isavar{mem}\ {\isacharparenleft}{\kern0pt}\isabound{k}\ \isabound{i}{\isacharparenright}{\kern0pt}\ {\isasymand}\ \isaconst{zf{\isacharunderscore}{\kern0pt}model{\isacharunderscore}{\kern0pt}core{\isachardot}{\kern0pt}zqc{\isacharunderscore}{\kern0pt}inacc}\ {\isacharparenleft}{\kern0pt}\isaconst{Restr}\ {\isacharparenleft}{\kern0pt}\isaconst{zf{\isacharunderscore}{\kern0pt}model{\isacharunderscore}{\kern0pt}core{\isachardot}{\kern0pt}zqc{\isacharunderscore}{\kern0pt}le}\ \isavar{mem}{\isacharparenright}{\kern0pt}\ {\isacharparenleft}{\kern0pt}\isaconst{zf{\isacharunderscore}{\kern0pt}model{\isacharunderscore}{\kern0pt}core{\isachardot}{\kern0pt}zqc{\isacharunderscore}{\kern0pt}ext}\ \isavar{mem}\ {\isacharparenleft}{\kern0pt}\isabound{k}\ \isabound{i}{\isacharparenright}{\kern0pt}{\isacharparenright}{\kern0pt}{\isacharparenright}{\kern0pt}{\isacharparenright}{\kern0pt}\ {\isasymand}\ {\isacharparenleft}{\kern0pt}{\isasymforall}\isabound{i}{\isachardot}{\kern0pt}\ \isaconst{Suc}\ \isabound{i}\ {\isacharless}{\kern0pt}\ \isavar{n}\ {\isasymlongrightarrow}\ \isavar{mem}\ {\isacharparenleft}{\kern0pt}\isabound{k}\ \isabound{i}{\isacharparenright}{\kern0pt}\ {\isacharparenleft}{\kern0pt}\isabound{k}\ {\isacharparenleft}{\kern0pt}\isaconst{Suc}\ \isabound{i}{\isacharparenright}{\kern0pt}{\isacharparenright}{\kern0pt}{\isacharparenright}{\kern0pt}\ {\isasymand}\ {\isacharparenleft}{\kern0pt}{\isasymforall}\isabound{i}{\isacharless}{\kern0pt}\isavar{n}{\isachardot}{\kern0pt}\ {\isasymexists}\isabound{u}{\isachardot}{\kern0pt}\ \isaconst{gzf{\isacharunderscore}{\kern0pt}frm{\isachardot}{\kern0pt}gml{\isacharunderscore}{\kern0pt}psat}\ \isavar{mem}\ {\isacharparenleft}{\kern0pt}{\isasymlambda}{\isacharunderscore}{\kern0pt}{\isachardot}{\kern0pt}\ \isabound{u}{\isacharparenright}{\kern0pt}\ \isaconst{rga{\isachardot}{\kern0pt}gml{\isacharunderscore}{\kern0pt}uZ}\ \isaconst{True}\ {\isasymand}\ \isaconst{zf{\isacharunderscore}{\kern0pt}model{\isacharunderscore}{\kern0pt}core{\isachardot}{\kern0pt}zqc{\isacharunderscore}{\kern0pt}ext}\ \isavar{mem}\ \isabound{u}\ {\isacharequal}{\kern0pt}\ \isaconst{zf{\isacharunderscore}{\kern0pt}model{\isacharunderscore}{\kern0pt}core{\isachardot}{\kern0pt}zqc{\isacharunderscore}{\kern0pt}ext}\ \isavar{mem}\ {\isacharparenleft}{\kern0pt}\isaconst{zf{\isacharunderscore}{\kern0pt}model{\isacharunderscore}{\kern0pt}core{\isachardot}{\kern0pt}zqc{\isacharunderscore}{\kern0pt}lev}\ \isavar{mem}\ \isavar{muni}\ \isavar{mpow}\ \isavar{mrep}\ {\isacharparenleft}{\kern0pt}\isabound{k}\ \isabound{i}{\isacharparenright}{\kern0pt}{\isacharparenright}{\kern0pt}{\isacharparenright}{\kern0pt}}%
}%

\newcommand{\GetSnip}[1]{%
    \ifcsname snippet--#1\endcsname%
        \csname snippet--#1\endcsname%
    \else%
        \PackageWarning{snips}{Snippet ``#1'' is undefined.}%
        \emph{Warning: Snippet ``#1'' is undefined.}%
    \fi%
}

\newcommand{\RawCartouche}[3]{\GetSnip{#1-#2-#3}}

\newcommand{\Cartouche}[3]{%
    {\isacartoucheopen}%
    \RawCartouche{#1}{#2}{#3}%
    {\isacartoucheclose}%
}
\newcommand{\Snippet}[1]{{%
  \newcount\i
  \i=0
  \loop
    \GetSnip{#1-\the\i}%
    \advance \i 1
  \ifcsname snippet--#1-\the\i\endcsname
  \repeat
}}

\newcommand{\SnippetPart}[3]{{%
  \newcount\i
  \i=#1
  \loop
    \ifnum \i=#2
      \renewcommand{\isanewline}{}%
    \fi
    \GetSnip{#3-\the\i}%
    \advance \i 1
    \ifnum \i>#2 {}
    \else \repeat
}}

\hypersetup{breaklinks=true}

\newcommand{\com}[1]{}

\long\def\note#1{}	%

\newcommand{\rga}{RGA\xspace}		%

\newcommand{\limp}{\rightarrow}		%
\newcommand{\liff}{\leftrightarrow}	%
\newcommand{\ldef}{\equiv}		%

\newcommand{\typestyle}[1]{\textsf{#1}\xspace}
\com{	%
\newcommand{\tbool}{\typestyle{bool}}

\newcommand{\tnat}{\typestyle{nat}}

}%
\newcommand{\tbool}{\typestyle{B}}	%

\newcommand{\tnat}{\typestyle{N}}

\newcommand{\judgment}[1]{\textsf{ #1}}

\newcommand{\jbool}{\judgment{\tbool}}

\newcommand{\jnat}{\judgment{\tnat}}

\newcommand{\snull}{\emptyset}		%
\newcommand{\snat}{\mathbb{N}}		%

\makeatletter
\newlength{\doublefracgap}
\DeclareRobustCommand{\doublefrac}[2]{%
  \mathinner{\mathpalette\doublefrac@{{#1}{#2}}}%
}
\newcommand{\doublefrac@}[2]{\doublefrac@@#1#2}
\newcommand{\doublefrac@@}[3]{%
  \ooalign{%
    \raisebox{\doublefracgap}{$\m@th#1\frac{#2}{\phantom{#3}}$}\cr
    \raisebox{-\doublefracgap}{$\m@th#1\frac{\phantom{#2}}{#3}$}\cr
  }%
}
\newcommand{\ddoublefrac}[2]{{\displaystyle\doublefrac{#1}{#2}}}

\makeatother

\newcommand{\irl}[1]{\ensuremath{\mathit{#1}}}		%

\newcommand{\infrule}[3][]{\cfrac{#2}{#3}\IfStrEq{#1}{}{}{\ \irl{#1}}}
\newcommand{\infeqv}[3][]{\ddoublefrac{#2}{#3}\IfStrEq{#1}{}{}{\ \irl{#1}}}
\newcommand{\infceqv}[4][]{\cfrac{#2\qquad}{}\ddoublefrac{#3}{#4}
				\IfStrEq{#1}{}{}{\ \irl{#1}}}

\newcommand{\suc}{\mathbf S}

\newcommand{\quo}[1]{\ulcorner{#1}\urcorner}

\newcommand{\tofn}[1]{\underline{#1}}

\SetSymbolFont{stmry}{bold}{U}{stmry}{m}{n}

\newtheorem{thm}{Theorem}[section]
\newtheorem{cor}[thm]{Corollary}
\newtheorem{lem}[thm]{Lemma}
\newtheorem{rem}[thm]{Remark}
\theoremstyle{definition}
\newtheorem{defi}[thm]{Definition}
\theoremstyle{plain}
\makeatletter
\@for\hyb@env:=thm,cor,lem,rem,defi\do{%
  \expandafter\edef\csname theH\hyb@env\endcsname{\noexpand\theHsection.\noexpand\arabic{thm}}}
\makeatother

\crefname{thm}{Theorem}{Theorems}
\crefname{cor}{Corollary}{Corollaries}
\crefname{lem}{Lemma}{Lemmas}
\crefname{rem}{Remark}{Remarks}
\crefname{defi}{Definition}{Definitions}

\providecommand{\oga}{OGA\xspace}	%
\providecommand{\iga}{IGA\xspace}	%
\providecommand{\oiga}{OIGA\xspace}	%
\providecommand{\gzf}{GZF\xspace}	%
\providecommand{\zfc}{ZFC\xspace}
\providecommand{\zf}{ZF\xspace}
\providecommand{\gsys}[1]{\textsf{GZF}\textsubscript{\textsf{#1}}\xspace}
\providecommand{\gbase}{\gsys{base}}	%
\providecommand{\gfull}{\gsys{full}}	%
\providecommand{\gminus}{\gsys{minus}}	%
\providecommand{\gbasefin}{\gsys{base,fin}}	%
\providecommand{\gfullfin}{\gsys{full,fin}}	%
\providecommand{\gfullrecs}{\gsys{full,recs}}	%

\providecommand{\tg}[1]{\textsf{#1}\xspace}
\providecommand{\PSati}{\tg{PSati}}	%
\providecommand{\PNind}{\tg{PNind}}	%
\providecommand{\PFound}{\tg{PFound}}	%
\providecommand{\PInf}{\tg{PInf}}	%
\providecommand{\PRecS}{\tg{PRecS}}	%
\providecommand{\pk}[1]{\textsc{#1}\xspace}
\providecommand{\ati}{\pk{ati}}	%

\providecommand{\jS}{\judgment{S}}	%
\providecommand{\seq}{\mathrel{\dot=}}	%
\providecommand{\smem}{\mathrel{\in}}	%
\providecommand{\sall}{\forall^{\mathsf s}}	%
\providecommand{\sex}{\exists^{\mathsf s}}	%
\providecommand{\semp}{\varnothing}	%
\providecommand{\spair}[2]{\{#1,#2\}}	%
\providecommand{\suni}{{\textstyle\bigcup}}	%
\providecommand{\spow}{\mathcal P}	%
\providecommand{\ssep}{\mathrm{sep}}	%
\providecommand{\srep}{\mathrm{rep}}	%
\providecommand{\sch}{\mathrm{ch}}	%
\providecommand{\somega}{\boldsymbol\omega}	%
\providecommand{\trz}{\tau}	%
\providecommand{\dec}[1]{#1\,\jbool}	%

\providecommand{\Sat}{\mathrm{Sat}}	%
\providecommand{\ChkS}{\mathrm{Chk}^{\mathrm s}_{\mathrm{ZFC}}}	%
\providecommand{\ChkSfin}{\mathrm{Chk}^{\mathrm s}_{\mathrm{ZFC}-\mathrm{Inf}}}	%
\providecommand{\ConS}{\mathit{Con}^{\mathrm s}_{\mathrm{ZFC}}}	%
\providecommand{\ConSfin}{\mathit{Con}^{\mathrm s}_{\mathrm{ZFC}-\mathrm{Inf}}}
\providecommand{\Mw}{M_{\omega}}	%

\providecommand{\isnus}{\textunderscore\penalty3000\hskip0pt\relax}
\providecommand{\isn}[1]{\textsf{\begingroup\let\_\isnus#1\endgroup}}
\newcount\hsnipcnt
\providecommand{\hsnipbody}[1]{%
  \hsnipcnt=1
  \loop
    \GetSnip{#1-\the\hsnipcnt}%
    \advance\hsnipcnt 1
  \ifcsname snippet--#1-\the\hsnipcnt\endcsname
  \repeat}
\providecommand{\isastmtof}[2]{%
  \par\smallskip\noindent\begin{minipage}{\linewidth}%
  {\small\begin{isabelle}\raggedright
  \textsf{#2}:\ \hsnipbody{#1}%
  \end{isabelle}}\end{minipage}\par\smallskip}
\providecommand{\hsniplabel}[1]{%
  \IfSubStr{#1}{+}{\StrBefore{#1}{+}[\hsnipbase]}{\def\hsnipbase{#1}}%
  \StrSubstitute{\hsnipbase}{-}{\_}}
\providecommand{\isastmt}[1]{\isastmtof{Hybrids-Paper-Statements:thm:#1}{\hsniplabel{#1}}}
\providecommand{\isastmtLoc}[1]{\isastmtof{Hybrids-Paper-Statements:thm:#1}{\hsniplabel{#1}\textrm{, locale form}}}
\providecommand{\thmnames}[2]{\par\smallskip\noindent{\small\upshape\raggedright
  Isabelle: #1.\if\relax\detokenize{#2}\relax\else\ #2\fi\par}}
\providecommand{\isalegend}[1]{\par\noindent{\small\upshape\raggedright Reading the display: #1\par}\smallskip}
\providecommand{\isaline}[2]{%
  \par\nopagebreak\smallskip\noindent\begin{minipage}{\linewidth}%
  \renewcommand{\SNIP}[2]{\expandafter\gdef\csname snippet--##1\endcsname{##2}}%
  \setbox0\hbox{\GetSnip{Hybrids-Paper-Statements:thm:#1-1}}%
  {\small\begin{isabelle}\raggedright
  \GetSnip{Hybrids-Paper-Statements:thm:#1-#2}%
  \end{isabelle}}\end{minipage}\par\smallskip}
\providecommand{\sri}{\pk{sri}}	%
\providecommand{\Tm}{T_{\mathsf{M}}}	%
\providecommand{\rgaSRI}[1]{\mbox{RGA${}+{}$\textsc{sri}$(#1)$}\xspace}	%
\providecommand{\rgaRI}{\rgaSRI{T}}	%
\providecommand{\rgaRIM}{\rgaSRI{\Tm}}	%

\providecommand{\hga}{HGA\xspace}	%
\providecommand{\gtg}{GTG\xspace}	%
\providecommand{\lent}[2]{\vdash^{#1}_{#2}}	%
\providecommand{\lvA}{\mathsf{A}}	%
\providecommand{\Ch}[1]{\mathrm{Ch}_{#1}}	%
\providecommand{\UA}{\mathrm{UA}}	%
\providecommand{\Unv}{\mathrm{Univ}}	%
\providecommand{\UnvF}{\mathrm{Univ}^{-}}	%
\providecommand{\srcU}{\mathsf{univ}}	%
\providecommand{\srcCh}[1]{\mathsf{ch}_{#1}}	%
\providecommand{\srcUA}{\mathsf{ua}}	%
\providecommand{\rlz}[2]{#1^{(#2)}}	%
\providecommand{\ConSx}[1]{\mathit{Con}^{\mathrm s}_{\mathrm{ZFC}+#1}}	%
\providecommand{\Ul}[1]{\mathrm{U}_{#1}}	%
\providecommand{\Tl}[2]{\mathrm{T}_{#1}(#2)}	%
\providecommand{\cUl}[1]{\dot{\mathrm{U}}_{#1}}	%
\providecommand{\Mun}[1]{\mathsf{M}_{\mathsf{U}}^{#1}}	%
\providecommand{\Munfin}[1]{\mathsf{M}_{\mathsf{U},\mathrm{fin}}^{#1}}	%

\providecommand{\rgaP}{\mbox{RGA$^{+}$}\xspace}	%
\providecommand{\igaP}{\mbox{IGA$^{+}$}\xspace}	%

\providecommand{\Mc}{\mathsf{M}}			%
\providecommand{\Mfin}{\mathsf{M}_{\mathrm{fin}}}	%
\providecommand{\Mu}{\mathsf{M}_{\mathsf{U}}}		%
\providecommand{\Mufin}{\mathsf{M}_{\mathsf{U},\mathrm{fin}}}	%
\providecommand{\Mpos}{\mathsf{M}^{+}}			%
\providecommand{\Mg}[1]{\mathsf{M}^{#1}}		%
\providecommand{\TTs}{\mathrm{TT}_{\mathrm{s}}}		%
\providecommand{\TTsn}{\mathrm{TT}_{\mathrm{s}}^{-}}	%
\providecommand{\TTl}{\mathrm{TT}_{\ell}}		%
\providecommand{\TTln}{\mathrm{TT}_{\ell}^{-}}	%
\providecommand{\TTa}{\mathrm{TT}^{a}}			%
\providecommand{\TTan}{\mathrm{TT}^{a,-}}		%
\providecommand{\er}[1]{\lvert #1\rvert}		%

\providecommand{\Jty}[2]{#1 \vdash #2\ \mathsf{type}}		%
\providecommand{\Jteq}[3]{#1 \vdash #2 = #3}			%
\providecommand{\Jel}[3]{#1 \vdash #2 : #3}			%
\providecommand{\Jeleq}[4]{#1 \vdash #2 = #3 : #4}		%
\providecommand{\Jmor}[3]{#1 \vdash #2 \Rightarrow #3}		%
\providecommand{\tcR}[3]{\dfrac{#1}{#2}\;\textsc{#3}}	%

\providecommand{\NT}{\mathrm{N}}			%
\providecommand{\Fin}[1]{\mathrm{N}_{#1}}		%
\providecommand{\FinEl}[2]{#2_{#1}}			%
\providecommand{\IdT}[3]{\mathrm{Id}_{#1}(#2,#3)}	%
\providecommand{\PiT}[2]{\Pi_{#1}\,#2}			%
\providecommand{\SigT}[2]{\Sigma_{#1}\,#2}		%
\providecommand{\UT}{\mathrm{U}}			%
\providecommand{\TdT}[1]{\mathrm{T}(#1)}		%
\providecommand{\refl}{\mathsf{r}}			%
\providecommand{\Sx}{\mathsf{S}}			%
\providecommand{\recN}{\mathsf{rec}}			%

\providecommand{\Cc}[2]{\mathcal{C}(#1,#2)}		%
\providecommand{\Ccl}[1]{\mathcal{C}(#1)}		%
\providecommand{\per}[1]{\mathsf{per}_{#1}}		%
\providecommand{\Val}{\mathsf{Val}}			%
\providecommand{\cmapp}[2]{#1\mathbin{\bullet}#2}	%
\providecommand{\num}[1]{\underline{#1}}		%

\providecommand{\Univ}{\mathrm{Univ}}			%

\providecommand{\HC}{\mathrm{HC}}			%
\providecommand{\hcin}{\mathrel{\in_{\HC}}}		%
\providecommand{\rimp}{\mathrel{\Rrightarrow}}		%

\providecommand{\artifacttag}{\texttt{hybrids-}\allowbreak\texttt{TAG}\xspace}

\title{Grounded Arithmetic Coexists with \\
	Classical Sets and Dependent Types: \\
	One System from Priced Extensions}
\author{Bryan Ford\\EPFL}
\date{}

\begin{document}
\maketitle

\begin{abstract}
Grounded arithmetic is a family of paracomplete proof systems: a
sentence may be neither true nor false, and is asserted only when a
computation or certificate backs it.  The base system RGA is
\emph{proof-grounded}: its formulas are programs, a universal statement
is true when RGA derives its open instance and every instance is true,
and RGA derives exactly the formulas that are true in this sense.
This paper asks whether such
reasoning can share one system with classical set theory and dependent
types, and what each extension costs: the hypothesis its consistency
rests on, and whether the extended system stays proof-grounded.

The main result is one calculus in which they coexist, \emph{hybrid
grounded arithmetic} (HGA): a grounded set
calculus with global choice, every optional rule package and a universe
axiom.  It has RGA's rules and contains RGA's derivations; it derives
a translation of every theorem of ZFC, formalized as a coded
natural-deduction calculus over well-formed formulas; and a
Martin-L\"of-style type calculus $\mathsf{M}$ (dependent products and sums, binary sums, finite types,
extensional identity, natural numbers, no universe) is read in it.
It is consistent and omega-grounded, its closed arithmetic
theorems being true in the omega model of computation, under one model
hypothesis: that there is a structure of sets with the laws of ZFC in
second-order form in which every set lies in a universe.  By a partly mechanized argument, every instance of the
hypothesis is, up to isomorphism, a structure $V_\kappa$ with $\kappa$ an inaccessible
limit of inaccessible cardinals.  HGA is not proof-grounded, by
a theorem with no model hypothesis: arithmetic totality is a derived rule in
it.  With that rule it also contains the derivations of OGA, which is
RGA with arithmetic totality.

Each extension has its price.  Without infinity the set calculus derives
no $0 = 1$, with no hypothesis; with infinity or universes, consistency
rests on model hypotheses, none instantiated in HOL.  With infinity,
totality of the set quantifier and number induction at formulas that
mention sets, the calculus derives a consistency sentence of the coded
ZFC.  The type calculus $\mathsf{M}$ is not added to any system as
rules: its judgments are read as derivations of a system, at sets and
at machine codes.  A second kind of extension stays proof-grounded: RGA with a
\emph{strict rule-implication} over a table of constants, an
implication whose introduction rule asks that the objects it speaks
about be numbers, where RGA's own implication asks that the hypothesis
be decided.  This system is consistent, by a theorem with no model hypothesis, at
every table that meets a table condition, and is proof-grounded when
the table is also computable on
codes.  At one such table it reads all of $\mathsf{M}$ and derives a
sentence of RGA's language that RGA does not: the type package is not
free.  No ordinal analysis or equiconsistency is claimed.  Every
theorem is mechanized in Isabelle/HOL.
\end{abstract}

\newpage
\setcounter{tocdepth}{2}
\tableofcontents
\newpage

\section{Introduction}
\label{sec:intro}

\emph{Grounded arithmetic} is a family of paracomplete proof systems,
in which a sentence may be neither true nor false, and in which a
statement may be asserted only when a terminating computation, or a
certificate, backs it~\cite{rga-paper}.  A \emph{certificate} for a
universal statement is a derivation, in the system itself, of the
statement's open instance (\cref{sec:base:cat}).  The base system
\rga\ (reflective grounded arithmetic) is \emph{proof-grounded}: its
formulas are programs, a universal
is true in it exactly when the system derives the certificate and every
instance is true, and the system derives exactly the formulas that are
true in this sense~\cite{rga-paper,iga-paper,siga-paper}
(\cref{sec:base:cat} has the precise definition).  This paper asks
whether such a system can take in the classical set theory of
Zermelo and Fraenkel (ZF) with choice, and a Martin-L\"of-style
dependent type theory, and what each costs.
The question for each extension is its
\emph{price}: the hypothesis on which the consistency of the extended
system rests, and whether the \emph{host}, the system that carries
the extension, stays proof-grounded.  The answer has two parts.  The
main result, stated next, is a coexistence theorem: one system holds
\rga's rules and the classical set theory of \zfc\ together.  The
second part is the accounting.  The extensions form a menu of rule
packages over one base, meant to be practical and modular; most
packages restate familiar principles, and each comes with its price
stated as a theorem.

\paragraph{The main result.}
The largest entry of the menu on the side of sets is one system in the
literal sense, a single fixed derivability relation.  It is the
grounded set calculus of \cref{sec:gzf} with every optional package of
rules and one axiom saying that every set lies in a \emph{universe}: a set
closed under the set-forming operations, in the sense of Tarski and
Grothendieck~\cite{trybulec90tarski,pak20grothendieck}.
This paper calls it \hga, \emph{hybrid grounded arithmetic}: an
arithmetic with a set theory.  The name stands for this one calculus
and for no family of systems.
\begin{quote}
\textbf{Main theorem} (informal; the formal statement is
\cref{thm:one}).  For \hga:
\begin{enumerate}
\item every derivation of \rga\ is a derivation of the system;
\item the system derives the translation of every closed theorem of
  \zfc;\footnote{Throughout this introduction, a theorem of \zfc, or
  of \zf, is a theorem of a coded natural-deduction calculus for that
  theory, over well-formed formulas and by a proof that stays within
  them (\cref{sec:transl:source}); ``the coded \zfc'' is this calculus.
  That the restriction to such proofs loses no theorem is predicted,
  not proved (\cref{sec:concl}).}
\item the system derives a consistency sentence for the coded \zfc, an
  arithmetic sentence that is true in the omega model exactly when
  that calculus has no proof of a contradiction;
\item a Martin-L\"of-style type calculus without universes is read in
  the system, and a contradiction of that type calculus, or of the
  type calculus with a universe at every natural number, would give
  the system's $0 = 1$;
\item under one model hypothesis, the full model hypothesis of
  \cref{sec:price:hyp} for a structure in which every set lies in a
  universe, the system does not derive $0 = 1$, and every closed
  sentence of \rga's language that it derives is true in the omega
  model.
\end{enumerate}
\end{quote}
The \emph{omega model} is a classical model of \rga's language: its
expressions are evaluated as programs over the natural numbers, an
expression whose evaluation does not end has no value, and a universal
is true when every numeral instance is true.  ``True'' is meant
classically here: nothing has to derive or compute that all the
instances are true.  A system is \emph{omega-grounded} when it is
sound for that model (\cref{sec:base:cat}).  So part~5 says that the system is consistent
and, for its closed arithmetic theorems, omega-grounded, under that
hypothesis.  \Cref{thm:one} is a
classical theorem about the system, and its part~5 has a second
clause, under the universe-axiom hypothesis of
\cref{sec:univ:sem} (there with an agreement premise for the
arithmetic part).  Neither hypothesis of part~5 is
instantiated in HOL, and neither is expected to be: each implies the
consistency of \zfc\ (argued in \cref{rem:price-noinst}; each hypothesis of part~5
contains a hypothesis of \cref{sec:price:hyp}, the universe-axiom
hypothesis through its fixed-point part).  By a partly mechanized argument after
Zermelo~\cite{zermelo30grenzzahlen}, every instance of the first
hypothesis is, up to isomorphism, a structure $(V_\kappa, \in)$ with
$\kappa$ an inaccessible limit of inaccessible cardinals: HOL proves
that each instance is a cumulative hierarchy whose ordinals form a
regular, uncountable, strong-limit cardinal and whose universes are the
levels at unboundedly many smaller such cardinals
(\cref{thm:univ-zermelo}; classical), and the isomorphism is argued from
this for the standard semantics of HOL.  The converse, and the same
description for the second hypothesis, are predictions
(\cref{sec:univ:sem}).

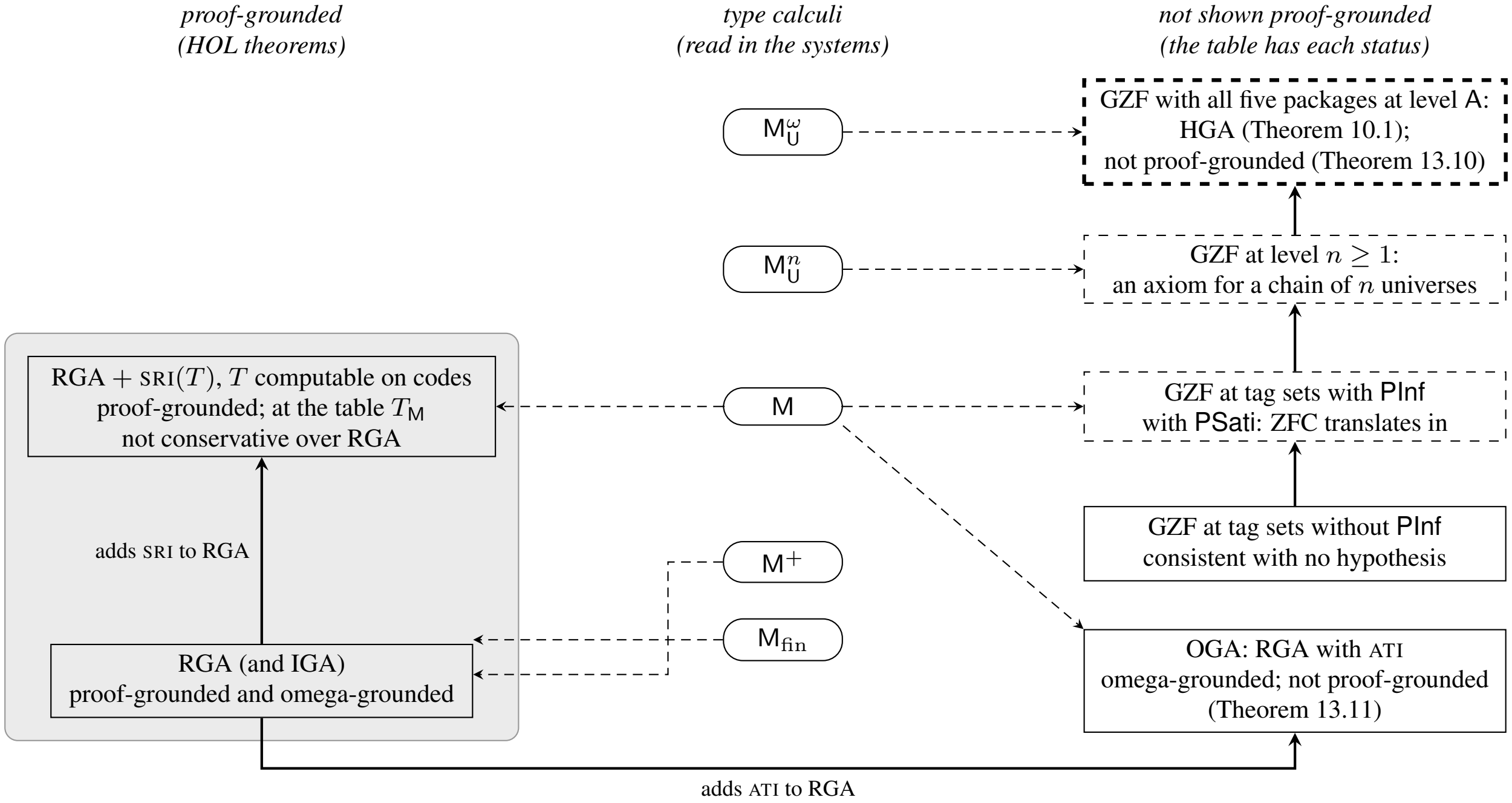
\begin{figure}[t]
\centering
\begin{tikzpicture}[
  font=\footnotesize,
  sys/.style={draw, rectangle, align=flush center, text width=4.4cm, inner sep=3pt},
  hyp/.style={sys, dashed},
  cal/.style={draw, rounded corners=6pt, align=center, inner sep=3pt, minimum width=1.3cm},
  adds/.style={->, >=stealth, thick},
  reads/.style={->, >=stealth, densely dashed},
  head/.style={align=center, font=\footnotesize\itshape}]
\node[sys] (rga) at (0,0) {\rga\ (and \iga)\\ proof-grounded and omega-grounded};
\node[sys, text width=4.9cm] (sri) at (0,3.0) {$\rgaRI$, $T$ computable on codes\\
  proof-grounded; at the table $\Tm$\\ not conservative over \rga};
\node[sys] (oga) at (11.3,0) {\oga: \rga\ with \ati\\ omega-grounded;
  not proof-grounded (\cref{thm:oga-not-pg})};
\node[sys] (gfin) at (11.3,1.5) {\gzf\ at tag sets without \PInf\\
  consistent with no hypothesis};
\node[hyp] (ginf) at (11.3,3.0) {\gzf\ at tag sets with \PInf\\
  with \PSati: \zfc\ translates in};
\node[hyp] (lev) at (11.3,4.5) {\gzf\ at level $n \ge 1$:\\ an axiom for a
  chain of $n$ universes};
\node[hyp, very thick] (one) at (11.3,6.0) {\gzf\ with all five packages
  at level $\lvA$:\\ \hga\ (\cref{thm:one});\\
  not proof-grounded (\cref{thm:one-not-pg})};
\node[cal] (mfin) at (5.7,0.45) {$\Mfin$};
\node[cal] (mpos) at (5.7,1.3) {$\Mpos$};
\node[cal] (mc) at (5.7,3.0) {$\Mc$};
\node[cal] (mun) at (5.7,4.5) {$\Mun{n}$};
\node[cal] (muw) at (5.7,6.0) {$\Mun{\omega}$};
\node[head] at (0,7.1) {proof-grounded\\ (HOL theorems)};
\node[head] at (5.7,7.1) {type calculi\\ (read in the systems)};
\node[head] at (11.3,7.1) {not shown proof-grounded\\ (the table has each status)};
\draw[adds] (rga) -- node[left, font=\scriptsize] {adds \sri\ to \rga} (sri);
\draw[adds] (rga.south) -- ++(0,-0.55) -| node[pos=0.25, below, font=\scriptsize]
  {adds \ati\ to \rga} (oga.south);
\draw[adds] (gfin) -- (ginf);
\draw[adds] (ginf) -- (lev);
\draw[adds] (lev) -- (one);
\draw[reads] (mfin) -- (rga.east |- mfin);
\draw[reads] (mpos.west) -- ++(-0.6,0) |- ([yshift=2pt]rga.east);
\draw[reads] (mc) -- (sri);
\draw[reads] (mc) -- (ginf);
\draw[reads] (mc.south east) -- (oga.north west);
\draw[reads] (mun) -- (lev);
\draw[reads] (muw) -- (one);
\begin{scope}[on background layer]
\node[fill=black!8, draw=black!40, rounded corners=4pt, inner sep=7pt,
  fit=(rga)(sri)] {};
\end{scope}
\end{tikzpicture}

\caption{The systems of this paper; \cref{tab:systems} gives each
system's status with the theorems behind it.  A solid arrow adds rules
or an axiom; in the right-hand column each arrow between set calculi leads to a system
that contains the derivations of the one below at the same or a larger
tag set, and every system shown contains the derivations of \rga.  A
dashed arrow says that a type calculus is read in a system; for the
calculi with indexed universes, the two upper arrows, it says only
that a contradiction of the calculus gives the system's $0 = 1$.
Inside the shaded box proof-groundedness is a HOL theorem; outside it
no system of the figure is shown proof-grounded.  A dashed border
marks a system whose consistency rests on a model hypothesis, of which
no instance is constructed; a solid border marks consistency with no
hypothesis.}
\label{fig:systems}
\end{figure}

\paragraph{How the two kinds of reasoning coexist.}
The theorem is a result, and not a matter of course, because of what
the base is.  \rga\ derives the excluded middle $\varphi \lor
\neg\varphi$ only at some formulas $\varphi$, which are then called
\emph{decided}, and its implication is introduced only at a decided
hypothesis; \zfc\ reasons classically at every formula of its
language.  The two kinds of reasoning meet through decidedness.  The
translation of \zfc\ changes no connective: it sends the membership
and equality atoms to those of the set calculus and the quantifier to
the set quantifier (\cref{sec:transl:tr}).  With the package of
\emph{set-level totality}, which makes a set quantifier decided when
its body is decided at every set, every translated formula is decided
when its free variables are sets (\cref{thm:gzf-pure}), and the classical rules at a
decided formula are \rga's own rules: excluded middle there, and
reductio at a decided hypothesis.  So classical logic is not added as
a second logic, and nothing is weakened by a double negation:
classical reasoning about sets is \rga's reasoning at the formulas
that set-level totality decides.  The theorem puts both kinds of
reasoning into one system and keeps the grounded part: \rga's rules
hold at every formula of the system, formulas about sets included, and
under the hypothesis the closed arithmetic theorems of the system are
true in the omega model.

The earlier system \oga\ is \rga\ with a rule of \emph{arithmetic
totality} (\ati)~\cite{oga-paper}, which concludes that a universal is
decided when the system derives that every instance is decided.  \oga\
is omega-grounded with no hypothesis, and classical
\zf\ without infinity, with or without choice, holds in it at the
hereditarily finite sets (\cref{thm:transl-hf}).  What this paper adds is the sets of \zfc\ with
infinity and universes, a global choice operator, and the type calculi, each with
its price named: for the system of the theorem, soundness for the
omega model rests on a model hypothesis,
and no consistency theorem without a hypothesis reaches it within HOL
(as expected, since HOL is contained
in \zfc~\cite{gordon93introduction,kuncar18consistent};
\cref{rem:price-noinst}).

The system is not proof-grounded
in the sense of \cref{sec:base:cat}, and that is a theorem with no
model or consistency hypothesis (\cref{thm:one-not-pg}; classical).  Arithmetic totality,
which \oga\ has as a rule, is a derived rule of the set calculus with
infinity, number induction and foundation (\cref{thm:gzf-ati}), and
with it no certificate evaluation, whatever its clauses at the set
formers, makes every theorem of the system true.  With that rule the
system also derives whatever \oga\ derives (\cref{thm:one-oga};
classical).  \oga\ itself is not proof-grounded either, again by a
theorem with no hypothesis (\cref{thm:oga-not-pg}; classical).

\paragraph{Two kinds of extension.}
The paper thus has two kinds of extension of \rga\ by packages of
rules.  The set packages
give the classical set theory of \zfc, and consistency then rests on a
model hypothesis.  The \emph{strict rule-implication} (\sri) of
\cref{sec:rimp} is a new implication, a package of two rules over a
table of constants.  In this paper the package serves the type calculi: read
at machine codes, a type of functions becomes an implication, and
\rga\ introduces its own implication only at a decided hypothesis
(the paragraph on the readings, below).  The package
keeps the host consistent by a HOL theorem with no hypothesis, and
proof-grounded at tables computable on codes; at one table that host reads the whole universe-free type
calculus and derives a sentence of \rga's language that \rga\ does not
derive (\cref{thm:sri-pgh,thm:gmd-nottot}).  The two kinds are not
combined: no calculus of this paper has both the set packages and the
rule-implication.  The type calculi are not a third kind of package:
no system has their rules, and they are read in the systems (the
paragraph on what ``package'' means, below).  \Cref{fig:systems} maps
the systems, and \cref{tab:systems} gives the status of each with its
theorems.

\begin{table}[t]
\centering\footnotesize
\begin{tabularx}{\textwidth}{@{}>{\RaggedRight\arraybackslash}p{0.18\textwidth}%
  >{\RaggedRight\arraybackslash}p{0.2\textwidth}%
  >{\RaggedRight\arraybackslash}X%
  >{\RaggedRight\arraybackslash}p{0.2\textwidth}@{}}
\toprule
System & What it adds & Status & Where\\
\midrule
\rga, \iga & the base; \iga\ adds induction along least fixed points &
  proof-grounded and omega-grounded (classical) &
  \cref{sec:base:cat}\\
\addlinespace
$\rgaRI$, $T$ computable on codes; $\rgaRIM$ &
  two rules for rule-implications over a table $T$ &
  proof-grounded; consistent with no hypothesis; at $\Tm$ it reads
  $\Mc$ and derives a sentence of \rga's language that \rga\ does not
  (all classical) &
  \cref{thm:sri-pgh,thm:sri-cons,thm:grk-read,thm:gmd-nottot}\\
\addlinespace
\oga & arithmetic totality (\ati) &
  omega-grounded~\cite{oga-paper}; not proof-grounded (classical, with
  no hypothesis on \oga) &
  \cref{sec:base:cat}; \cref{thm:oga-not-pg}\\
\addlinespace
\gzf, tag sets without \PInf & sets as a second kind of value, with
  the set rules &
  consistent with no hypothesis (classical); proof-grounded: open, and
  argued not with \PSati &
  \cref{thm:price-fin}; \cref{tab:price}\\
\addlinespace
\gzf, tag sets with \PInf & infinity; with \PSati\ the coded \zfc\
  translates in &
  consistent under a model hypothesis, and closed arithmetic theorems
  true in the omega model under the full or the weak one (classical);
  not proof-grounded at the tag sets that also contain \PNind\ and
  \PFound\ (classical, with no hypothesis); at the others, argued or
  predicted not &
  \cref{thm:transl-embed,thm:price-sound,thm:price-arith,thm:one-not-pg};
  \cref{sec:pgfront:argued}\\
\addlinespace
\gzf\ at level $n \ge 1$ & an axiom: a chain of $n$ universes &
  consistent under the level's model hypothesis (classical);
  not proof-grounded at the tag sets that contain \PInf, \PNind\ and
  \PFound\ (classical, with no hypothesis); otherwise not examined &
  \cref{thm:univ-sound,thm:one-not-pg}\\
\addlinespace
\gzf\ with all five packages at level $\lvA$ & the universe axiom &
  the main theorem: consistent, and closed arithmetic theorems true in
  the omega model, under a model hypothesis (classical); contains
  \oga's derivations (classical); not
  proof-grounded (classical, with no hypothesis) &
  \cref{thm:one,thm:one-oga,thm:one-not-pg}\\
\midrule
$\Mfin$, $\Mpos$, $\Mc$, $\Mun{n}$, $\Mun{\omega}$ &
  type calculi, read in the systems &
  $\Mfin$ in every calculus with \rga's rules over \rga's own syntax; $\Mpos$ in \rga; $\Mc$
  in $\rgaRIM$, in hosts with \ati\ and in \gzf\ with \PInf; $\Mun{n}$
  at level $n$ and $\Mun{\omega}$ at level $\lvA$, through the
  reduction of a contradiction to $0 = 1$ (all classical) &
  \cref{thm:pf-fin,thm:tk-soundP,thm:grk-read,thm:tk-soundT,thm:ts-reduce,thm:ts-tower-reduce,thm:one}\\
\bottomrule
\end{tabularx}
\caption{The systems of \cref{fig:systems}: what each adds, its status
with the viewpoint of each claim, and where the paper states it.
$\Mc$ is the universe-free type calculus, $\Mfin$ its part without the
natural numbers, $\Mpos$ its part with products over positive domains,
and $\Mun{n}$ the calculus with $n$ indexed universes ($\Mun{\omega}$:
a universe at every natural number); for the calculi with indexed
universes the table cites the reduction of a contradiction to the
level's $0 = 1$.  The calculus with one universe of
\cref{sec:tsets:univ} is not shown.}
\label{tab:systems}
\end{table}

\paragraph{The packages and their prices.}
For sets the extensions are \emph{rule packages} in the literal sense:
a package is a bundle of inference rules with its own interface, added
to the entailment of one calculus, and a system is a choice of packages
over one common base (\cref{sec:base:sets}).  The base is \rga\ and its
extensions by single rules: \iga\ adds induction along least fixed
points~\cite{iga-paper}, and \oga\ adds arithmetic totality
(\ati)~\cite{oga-paper}.  Over this
base,
the set packages form one \emph{grounded set calculus}, written \gzf,
with sets as a second kind of value beside \rga's numbers.  The rules
for extensionality, the empty set, pairs, unions, power sets,
separation and replacement at decided bodies, bounded set quantifiers,
a decided form of $\in$-induction, a global choice operator and a
conversion rule are always present.  Five further packages are
optional, each selected by a tag: totality of the unbounded set
quantifier (\PSati), number induction at bodies that mention sets
(\PNind), $\in$-induction at every body (\PFound), infinity (\PInf),
and set-valued recursion (\PRecS).  A \emph{tag set} is a choice of
tags, and so of a system.

The prices differ by package.
The set calculus without set-level totality, infinity and set-valued
recursion is interpreted, in one direction, at the hereditarily finite
sets of every calculus that has \rga's rules.  Each of its
derivations translates into a derivation in \rga, so its consistency
costs nothing beyond \rga's (a relative-consistency statement;
\cref{thm:price-rga}).  The closed theorems of classical \zf\ without
infinity hold in \oga\ under the hereditarily
finite reading.  The coded \zfc\ translates into the set calculus as
soon as set-level
totality and infinity are present, and there the price is a hypothesis
about a structure of sets.  What the price buys is classical reasoning
about sets and, with number induction added, a derivation of the
consistency sentence of a coded proof checker for \zfc\ whose
acceptance is exact for the coded calculus.

Universes are not a
further package of rules.  A \emph{level} places finitely many closed
axioms in front of the set calculus, saying that there is a membership
chain of $n$ universes (the level~$n$) or that every set lies in one
(the level written $\lvA$), and its price is
a hypothesis about a structure with such universes.  What a universe
buys is visible inside it.  There the calculus derives the
relativization of each axiom of \zfc\ with no set-level totality; the
proofs of the unrelativized schemas use set-level totality.

The price table of \cref{sec:table} sets the packages,
hosts and \emph{warrants}, the facts each consistency or value result
rests on, side by side.

\paragraph{What ``package'' means.}
The strict rule-implication is a package in the same literal sense as
the set packages: two rules over a table $T$ of constants, added to
\rga\ to give the host $\rgaRI$.  The dependent type calculi are not
packages in this sense.  Each is a separate calculus, an inductive
definition of derivable judgments, and a \emph{reading} of a type
calculus in a host sends each derivable judgment to a derivation, or a
family of derivations, of the host.  No rule of a type calculus is a
rule of any host, so no calculus is offered that combines type rules
with host rules.  In this paper, ``the type packages'' means the type
calculi with their readings.

\paragraph{The readings of the type calculi.}
The type calculi have two readings, at sets and at machine codes, and
the reading at codes has three instances.  The readings go through one
rule induction over each calculus and two semantic layers
(\cref{sec:tsets:gen}).  At sets, types become sets and elements become members.
At codes, a closed element of a type calculus is compiled to a number,
the code of a program for a small applicative machine whose steps are
primitive recursive, and the element's \emph{value} there is the
numeral that the machine reaches from that code
(\cref{sec:tcodes:machine}).  A type is read at codes as a relation
between codes, given by a formula of the host, and a dependent
product, the type of functions, is then read as an implication: from
the hypothesis that the arguments are related at the domain, the
results are related at the codomain.  The reading uses, at every
product, an introduction rule for this implication, and \rga\ has one
only at a decided hypothesis.  The three instances are three
treatments of this one obstruction.  The first instance restricts the
domains of products to \emph{positive} types, the types built without
products, where \rga\ decides the hypothesis.  The second instance
adds arithmetic totality, which decides every hypothesis the reading
meets.  The third instance adds a new implication, the strict
rule-implication, whose introduction rule asks instead that the
objects the implication speaks about be numbers.  Introducing an implication with no side condition at all is excluded by Curry's paradox
(\cref{thm:pf-curry}).  The reading at sets and each instance of the
reading at codes has its own price.
\begin{itemize}
\item \emph{At sets inside the set calculus}: the universe-free
  calculus, and there also a calculus
  with universes indexed by natural numbers, whose consistency reduces
  to that of the set calculus at the level with as many universes.
\item \emph{At machine codes in \rga} (the first instance): the part
  of the universe-free calculus with
  products over positive domains.
\item \emph{At machine codes in hosts with \ati} (the second
  instance): the whole universe-free calculus.
\item \emph{At machine codes in $\rgaRI$} (the third instance), at a
  table $T$ of constants indexed by type size: the whole universe-free
  calculus again.
\end{itemize}

\paragraph{The strict rule-implication.}
The host of the third instance extends \rga\
by a package of its own, \sri, as \oga\ extends it by \ati.  A table
lists extension constants, each with an
arity, a rank and an antecedent.  A \emph{rule-implication} applies
a constant to arguments, its \emph{slots}, and to a body; it is read
``for these slots, from the antecedent infer the body''.  Its
introduction rule does not ask the antecedent to be decided, unlike the
deduction theorem of \rga's implication.  It asks instead that
the slots be numbers.  ``Strict'' is meant as in strict evaluation:
every slot must be derivably a number, and a rule-implication is true
(its only possible value) only when every slot has a numeral value.
The implication whose introduction rule asks nothing of the
hypothesis but well-formedness, which Curry's argument makes
inconsistent over \rga\ (\cref{thm:pf-curry}), is called \emph{the
unrestricted rule-implication} throughout.  The
table must meet a \emph{table condition}, which limits how a constant's
antecedent may mention constants of the constant's own rank or higher
(\cref{sec:rimp:pkg}); some one-constant data without the condition
derive $0 = 1$ (\cref{thm:sri-bad}).  Every table this
paper uses is a \emph{table without self-mention}: whenever the slots
of a constant mention only constants of lower rank than that constant,
so does its antecedent.  Such tables meet the condition
(\cref{def:sri-tab,thm:sri-tab-lv}).

\paragraph{Reading the results.}
Every result of this paper is machine-checked in Isabelle/HOL unless
it is marked as an argument or as a prediction, and it is a classical
theorem about the systems unless it is marked as a derivation in a
named system.  A
\emph{classical} claim is a HOL theorem about a system: about its
derivability relation, its models, or its non-derivability, true of
the system from outside by classical reasoning.  A claim
labeled \emph{a derivation in} a named system is
one formula that the named system itself derives; the companion
papers call such claims \emph{grounded}, and this paper names
the system instead, because ``grounded'' is already part of the names
of its calculi.  A \emph{remark}, or a claim labeled \emph{argued},
is an argument that is not mechanized as a named theorem, and a
\emph{prediction} is a claim the paper expects but does not argue in
full.  A theorem header carries a title and
its viewpoint label.  Below each statement a small line that begins
``Isabelle:'' names the machine-checked facts and, where there is one,
the appendix with the proof.  That line, the printed Isabelle
statements and the lines that read them can be skipped; \cref{sec:base:gcalc} says how to read the
printed statements, and the generated statements that the main text
does not print are in the appendices.

\paragraph{How to read this paper.}
\Cref{sec:base} recalls \rga\ and defines the semantic categories;
\cref{sec:gzf,sec:transl,sec:price,sec:adopt,sec:univ} are the side of
sets; \cref{sec:tcalc,sec:tsets} define the type calculi and read them
at sets; \cref{sec:one} states the main theorem;
\cref{sec:tcodes,sec:rimp,sec:pgfront} are the proof-grounded side,
with the reading at codes, the strict rule-implication and the
frontier; \cref{sec:table,sec:related,sec:concl} hold the price table,
the related work and the open problems.
\begin{itemize}
\item \emph{With one hour:} this introduction; the definition of
  proof-grounded (\cref{sec:base:cat}); the main set theorems
  (\cref{thm:transl-embed} with \cref{cor:transl-con},
  \cref{thm:price-sound,thm:price-fin}, and
  \cref{thm:adopt-con,thm:adopt-exact}); the one-system section
  (\cref{sec:one}); the two theorems on the rule-implication host
  (\cref{thm:sri-pgh,thm:gmd-nottot}), with the boxed overview in
  \cref{sec:rimp:eval}; and the conclusion (\cref{sec:concl}).
\item \emph{For set theory:} \cref{sec:base:cat,sec:base:sets}, then
  \cref{sec:gzf,sec:transl,sec:price,sec:adopt,sec:univ} and
  \cref{sec:one}, whose part on types uses only the statements of
  \cref{sec:tsets}.  \Cref{sec:tcodes,sec:rimp,sec:pgfront} can
  wait.
\item \emph{For type theory:} \cref{sec:base:rga,sec:base:cat}, then
  \cref{sec:tcalc} with its term model (\cref{sec:tcalc:tm}),
  \cref{sec:tsets,sec:tcodes}, and in \cref{sec:rimp} the opening, the
  package (\cref{sec:rimp:pkg}), the boxed overview of
  \cref{sec:rimp:eval} with \cref{thm:sri-ri}, and then
  \cref{sec:rimp:read,sec:rimp:val,sec:rimp:price}.  Of the side of
  sets, \cref{sec:tsets} uses the definition of the calculus
  (\cref{def:gzf}), the hypotheses of \cref{sec:price:hyp} and, for the
  indexed universes, the levels (\cref{def:univ-levels}).
\item \emph{For proof theory:} \cref{sec:base}; the set calculus
  without infinity (\cref{sec:price:fin,sec:price:rga}); in
  \cref{sec:rimp}, the package, the evaluation, the price of the type
  package and computability
  (\cref{sec:rimp:pkg,sec:rimp:eval,sec:rimp:price,sec:rimp:comp});
  \cref{sec:pgfront}; and the map of consistency
  (\cref{sec:table:con}).  Of the readings, the statement of
  \cref{thm:grk-read} suffices at first.
\end{itemize}
The appendices hold the hypotheses
in full (\cref{sec:app-hyp}), the transcription of Smith's rules
(\cref{sec:app-smith}), the sessions, every result with its Isabelle
names, and the artifact
(\cref{sec:app-sessions,sec:app-results,sec:app-artifact}), and then
the proofs of the key theorems
(\cref{sec:app-sets,sec:app-types,sec:app-codes,sec:app-rimp,sec:app-univ}).

\paragraph{Contributions.}
\begin{itemize}
\item \emph{One system, \hga} (\cref{sec:one}).  The main theorem above
  (\cref{thm:one}), and a map of consistency that sorts what is known of
  every system of the paper into three grades (\cref{sec:table:con}).
\item \emph{An interface of packages and one set calculus over it}
  (\cref{sec:base,sec:gzf}).  The set calculus is one inductive
  entailment parametric in its tag set.  It is monotone in the tags,
  contains every derivation of \rga, decides pure set formulas under
  set-level totality, and is recursively enumerable at each tag set,
  in the mechanized sense fixed after \cref{thm:gzf-re}
  (\cref{thm:gzf-mono,thm:gzf-pure,thm:gzf-re}).
\item \emph{Classical set theory translates in} (\cref{sec:transl}).
  Every theorem of the coded \zf\ or \zfc\ translates into the set
  calculus at every tag set with \PSati\ and \PInf\
  (\cref{thm:transl-embed}).  So if the set calculus at such a tag set
  derives no $0 = 1$, the coded calculus has no proof of a
  contradiction: a relative-consistency statement, which gives a lower
  bound and no upper bound (\cref{cor:transl-con}).
\item \emph{The price of the set packages} (\cref{sec:price}).  A
  classical evaluation semantics, and a ladder of hypotheses about a
  structure of sets, each implying the next and the last implying
  consistency (\cref{thm:price-ladder,thm:price-sound}).  Without the
  infinity package no tag set derives $0 = 1$, with no hypothesis
  (\cref{thm:price-fin}), and without set-level totality, infinity and
  set-valued recursion the calculus is interpreted in every calculus
  with \rga's rules (\cref{thm:price-rga}).
\item \emph{What the set packages buy} (\cref{sec:adopt}).  At every
  tag set with \PSati, \PNind\ and \PInf, the set calculus derives an
  arithmetic $\Pi_1$ sentence, the consistency sentence of a coded
  checker for \zfc\ (a derivation in \gzf; \cref{thm:adopt-con}); the
  sentence is true in the omega model exactly when the coded \zfc\ has
  no proof of $\neg(v_0 = v_0)$ (\cref{thm:adopt-exact}).  With \PSati\
  and \PNind\ the calculus derives the compositional clauses of a
  satisfaction term for set formulas as closed sentences (a derivation
  in \gzf; \cref{thm:adopt-clauses}).  Two truth theories over \zf\
  translate in as well (\cref{thm:adopt-truth}).
\item \emph{Universes for the set calculus} (\cref{sec:univ}).  A
  \emph{level} is a finite set of closed axioms in front of the set
  calculus: a membership chain of $n$ universes, or the universe
  axiom.  Inside any universe the calculus derives the relativization
  of each axiom of \zfc\ with no set-level totality (one derivation in
  \gzf\ per axiom instance; \cref{thm:univ-zfc}), and a level is sound
  under a hypothesis about a structure with universes
  (\cref{thm:univ-sound}).
\item \emph{Dependent type calculi and their readings}
  (\cref{sec:tcalc,sec:tsets,sec:tcodes}).  Martin-L\"of-style
  extensional calculi: $\Mc$ without a universe, $\Mu$ with one, and
  the parts $\Mfin$ and $\Mpos$ of $\Mc$, compared with Smith's
  rules~\cite{smith84interpretation} through a transcription
  (\cref{thm:tc-smith}).  That $\Mc$
  derives no closed element of the empty type is a theorem with no
  hypothesis, by Smith's two-valued
  interpretation~\cite{smith88independence} (\cref{thm:tc-phi}), and a
  term model shows this again and also that $\Mc$ does not derive
  $0 = \Sx\,0$ (\cref{thm:tc-tm-con}).  $\Mc$ is read at sets
  (\cref{thm:ts-reduce}), and the calculi with indexed universes are reduced to the levels
  (\cref{thm:ts-tower-reduce}); at machine codes, $\Mpos$ is read in
  \rga\ and $\Mc$ in every host with \ati\
  (\cref{thm:tk-soundP,thm:tk-soundT}; each instance of a reading is a
  derivation in the host).  The compiled code of a closed element of
  the natural numbers has exactly one numeral value, for $\Mpos$ in
  \rga\ and for $\Mc$ in every omega-sound host with \ati, \oga\ the
  one instance (\cref{thm:tk-codeval,thm:tk-codevalT}).
\item \emph{The strict rule-implication over \rga} (\cref{sec:rimp}).
  At every table $T$ the host \rgaRI\ is sound and complete for an
  \emph{extended certificate evaluation}, \rga's evaluation with a
  clause for rule-implications, and so is consistent
  (\cref{thm:sri-sound,thm:sri-true,thm:sri-cons}); at every table
  \emph{computable on codes} (\cref{thm:sri-tabre}) the host is
  proof-grounded (\cref{thm:sri-pgh}).  At the type-layer table $\Tm$,
  whose constants are indexed by type size, the host \rgaRIM\ reads
  all of $\Mc$ with no guard and no totality rule
  (\cref{thm:grk-read}).  The type package is not free: the host
  \rgaRIM\ derives a sentence of \rga's language that is true in the
  omega model and that \rga\ does not derive, so the host is not
  conservative over \rga\ (\cref{thm:gmd-nottot}).  The host's
  derivability is recursively enumerable at tables computable on codes
  and is not recursive, and the rule of \ati\ is not admissible in the
  host at tables without self-mention
  (\cref{thm:sri-re,thm:sri-undec,thm:sri-noati}).  The general theory
  of the package is the subject of a companion
  paper~\cite{siga-paper}; \cref{sec:rimp} says which results are new
  here.
\item \emph{The proof-grounded frontier} (\cref{sec:pgfront}).  Which
  packages a proof-grounded host can take, and where the boundary lies.
  On the proof-grounded side, $\Mfin$ is read in every calculus with
  \rga's rules over \rga's own syntax, \rga\ and \iga\ included, at the hereditarily finite
  sets (each instance a derivation in the host; \cref{thm:pf-fin}),
  and \rga\ and \iga\ with their adoption rules (the reflection rule
  of the G\"odel paper~\cite{goedel-paper}, keyed to each system's
  checker) are proof-grounded (classical;
  \cref{thm:pf-adopt,cor:pf-adopt}).  The unrestricted
  rule-implication derives
  $0 = 1$ over \rga's rules (Curry's paradox; \cref{thm:pf-curry}), and
  membership between two elements of the sets paper's hereditarily
  enumerated core~\cite{gset-paper} is undecided in \rga\ and \iga\ at
  some index of an explicit family (\cref{thm:pf-hc}).  On the other
  side of the boundary, the set calculus at every tag set with
  infinity, number induction and foundation has arithmetic totality as
  a derived rule, contains \oga's derivations and is not
  proof-grounded, and \oga\ itself is not proof-grounded (classical,
  with no hypothesis;
  \cref{thm:gzf-ati,thm:one-oga,thm:one-not-pg,thm:oga-not-pg}).
\item \emph{The price table} (\cref{sec:table}), calculus by host by
  warrant.
\end{itemize}

\paragraph{Scope of all results.}  Four limits hold throughout, and
later sections state only what is specific to a theorem.  First, a
remark, an argued claim and a prediction are not mechanized as named
theorems.  Second, the type layer is a provability account: every
``value'' result, except those of the term model
(\cref{sec:tcalc:tm}), concerns the numeral value of a compiled code
under the machine, not the reduction of a source term, and no
normalization result and no result about open source terms is claimed;
whether the calculus derives the equation of a closed element with the
numeral of its value (judgmental canonicity) is open
(\cref{sec:concl}).  Third, every consistency claim about the set
calculus with its infinity package is relative to a stated hypothesis
about a structure of sets, named in the theorem, and no such hypothesis
is instantiated in HOL (\cref{rem:price-noinst}); without infinity the
consistency claims hold with no hypothesis.  For a classical theory
$T$, a system that is sound relative to such a hypothesis for $T$ is
called \emph{$T$-grounded}, so the set calculus with infinity is
\zfc-grounded under each hypothesis of \cref{sec:price}; the name does
not mean consistent relative to \zfc\ (\cref{sec:base:cat}).  Fourth,
on strength the paper has relative-consistency statements only, proved
in HOL, and \cref{sec:table:con} collects them: apart from these
bounds, no upper bound, no ordinal analysis and no equiconsistency is
claimed.  The reading guide of the price table (\cref{sec:table})
restates these limits for the table's rows.

\paragraph{AI disclosure.}
The machine-checked proofs and the first drafts of this paper's text
were produced with substantial assistance from Claude models from
Anthropic, working under the direction and review of the author (the
\hyperref[sec:ai]{AI Contribution Statement} after the conclusion, and
the artifact paragraph of \cref{sec:app-artifact}).

\section{The Grounded Base and the Package Interface}
\label{sec:base}

This section recalls what the paper assumes of grounded arithmetic,
fixes the vocabulary, and describes the interface over which every
package is stated.  The companion paper on \rga~\cite{rga-paper}
develops the base system in full; the sets
paper~\cite{gset-paper} uses the same interface for the hereditarily
finite sets.

\subsection{The base system}
\label{sec:base:rga}

\rga\ (reflective grounded arithmetic) is a first-order system over
untyped syntax.  Variables are de Bruijn indices $v_0, v_1, \dots$;
the syntax has zero, successor, equality, application, a $\lambda$
binder, a primitive recursor $\mathbf R$, negation, disjunction and a
universal quantifier $\mathbf A$ applied to a family, so that
$\mathbf A \cdot u$ says that every numeral instance $u \cdot
\tofn n$ holds.  A piece of this syntax that may denote a value is an
\emph{expression}, well formed or not.  The object language's
\emph{terms} and \emph{formulas} are its well-formed expressions; in
\rga\ the two coincide, since \rga\ has no split between terms and
formulas.  The two-sorted languages that
appear later keep them apart: in the language of \zf, the terms are
the variables, and the formulas are built from membership and equality
atoms between variables by negation, disjunction and the universal
quantifier.

An expression may compute forever, and then it simply has no value.
\rga's only typing judgment is $t\,\jnat$, which asserts that $t$
denotes a natural number.  It is derived by rules that run $t$'s
evaluation backward from the numeral it reaches, and any rule that
uses a value demands this evidence first; the companion papers call
the discipline \emph{habeas quid}.  The judgment $\dec{\varphi}$ is by
definition the disjunction $\varphi \lor \neg\varphi$, and $\varphi$
is \emph{decided} when $\dec{\varphi}$ is derivable.  This is a
proof-theoretic notion, not algorithmic decidability: what is
derived is the disjunction, which under hypotheses is not a derivation
of either disjunct.  Implication is material, $\chi \limp \psi$ being
$\neg\chi \lor \psi$, and the deduction theorem holds only at decided
hypotheses: from a derivation of $\psi$ under $\chi$, the implication
$\chi \limp \psi$ follows when $\chi$ is decided.  Explosion holds in
the form that a sentence and its negation together derive $0 = 1$;
what a paradox such as the Liar fails to supply is the pair of
derivations, so the Liar has no value and the logic is paracomplete.
\rga\ is a proof system of 42 rules, stated as rules of an entailment
$\Gamma \vdash c$ between a finite context and a conclusion.  A
\emph{former} is a constructor of syntax: \rga's own constructors
above, and, in later sections, the set formers, the type and object
formers of the type calculi, and the constant of a rule-implication
applied to its arguments.

Two extensions of \rga\ by a single rule recur.  \oga\ adds
\emph{arithmetic totality} (\ati): if the system derives that every
instance of a universal is decided, the universal is
decided~\cite{oga-paper}.  \iga\ adds ground induction, induction
along a least fixed point that the system proves a number to belong
to~\cite{iga-paper}.

\subsection{Generic calculi}
\label{sec:base:gcalc}

Most theorems below are proved once for a class of systems and then
instantiated; \cref{sec:table:one} collects what the instances give
at one system, the set calculus with every package at the level with
the universe axiom.  In the Isabelle
development, a bundle of assumed inference rules is a \emph{locale}, a
named interface with parameters and assumptions; a theorem proved in
a locale holds at every \emph{interpretation} of it, that is, at every
choice of parameters for which the assumptions are proved.

The viewpoint labels and the printed statements of the theorems below
are read as follows (\cref{sec:intro} introduces the labels).  A
derived rule (``if $\vdash a$ then $\vdash c$''), a non-derivability,
and an equivalence between two derivability statements are classical
claims, even where every derivation they mention is a derivation in
the system.  A definition environment states the
assumptions of a locale or the clauses of a predicate.  A fact stated
in a locale is printed without the locale's
assumptions, and the legend or the names line then names the locale, unless its display is
marked \emph{locale form}: a display so marked has the locale's
predicate as a hypothesis.

Three locales describe the base.
\begin{itemize}
\item A \emph{generic calculus} is an entailment relation between
  finite contexts and well-formed expressions that is closed under
  \rga's 42 rules (the locale \isn{gcalc}).  \rga, \iga, \oga\ and
  every other system of the companion papers interpret it.
\item A generic calculus has the \emph{strip} property when whatever
  it derives from a context, it also derives from the context's
  well-formed members alone (\isn{gcalc\_strip}).  The property is a
  metatheorem of \rga\ proved by induction over proof lists, and it
  enters as an assumption only where it is consumed.
\item A generic calculus with \ati\ is one closed under the rule
  \[
    \frac{\Gamma \vdash \mathbf A \cdot \lambda.\,\dec{(u \cdot v_0)}}
         {\Gamma \vdash \dec{(\mathbf A \cdot u)}}
  \]
  (\isn{gcalc\_ati}).  \oga\ is \rga\ with this rule, so \oga's
  entailment is an interpretation of the locale, and so is every system above it
  that has \ati.
\end{itemize}
The same rules can be stated over a larger syntax.  A signature is a
well-formedness predicate and a head-step relation that extend \rga's;
over a signature, \rga's rules are the same 42 rules with one change:
number induction is kept at bodies of \rga's own signature
(\isn{gcalc\_sig}), and number induction at every body of the larger
signature is a separate package (\isn{gcalc\_sig\_nind}).  The set
calculus of \cref{sec:gzf} is a calculus over such a signature, and
\cref{sec:gzf:tags} explains why number induction there is a package
of its own.

\subsection{Semantic categories}
\label{sec:base:cat}

The companion papers sort their systems by what makes a theorem true.
This subsection fixes the category words, and the paper uses each in
the one sense given here.
A \emph{certificate} for a universal $\mathbf A \cdot u$ is a
derivation, in the system, of the open instance $u \cdot v_0$ from the
hypothesis $v_0\,\jnat$.  An \emph{evaluation} gives truth values to
some formulas and no value to the others.

\paragraph{Proof-grounded.}  In plain words, a system is proof-grounded
when three things hold.  Its formulas are programs.  ``For all $x$,
$P(x)$'' is true when the system derives $P(x)$ for an arbitrary $x$
and every instance $P(n)$ is true.  And the system derives exactly the
formulas that are true in this sense.

Precisely, take \rga's language first.  Computation settles every
former but one: for instance, a disjunction is true exactly when a
disjunct is true, and a negation exactly when its argument is false.
The universal quantifier is the one former that computation does not
settle, and it has a certificate clause: $\mathbf A \cdot u$ is true
exactly when the system derives the certificate, $u \cdot v_0$ from
$v_0\,\jnat$, and every numeral instance $u \cdot \tofn n$ is true; it
is false exactly when the system refutes a numeral instance and that
instance is false.  The \emph{certificate evaluation} of a system is
the least evaluation that agrees with computation and has this clause;
nothing is both true and false in it~\cite{coind-paper}.  In a larger
language every further former that computation does not settle has a
clause of the same shape: a formula with such a former has a value
exactly when the system derives the premises of the rule that
introduces it with that value, and what those premises say is true.
In the language of the host of \cref{sec:rimp}, the one further such
former is the rule-implication (\cref{sec:rimp:eval}).  A system is
\emph{proof-grounded} when its theorems are recursively enumerable and
its theorems are exactly the formulas true in its certificate
evaluation.  ``Exactly'' covers open formulas: the mechanized
equivalences are stated for every well-formed formula, open or closed.
This is the sense of the companion paper on the strict
rule-implication~\cite[definition ``Proof-grounded host'',
\isn{rga.sgm\_pg}]{siga-paper}.\footnote{The mechanized theorems have
that definition's form (\cref{def:sri-pgh}), which asks for a primitive
recursive check of one step of a proof list where the sentence above
asks for enumerability.  The enumerability of the derivable judgments
is a separate mechanized fact for each system of the table that
follows.}

Four kinds of system of this paper are proof-grounded (classical).
\begin{center}
\small
\begin{tabular}{@{}p{0.36\linewidth}p{0.34\linewidth}p{0.22\linewidth}@{}}
\toprule
system & condition & reference \\
\midrule
\rga & none & \cite{rga-paper} \\
\iga & none & \cite{iga-paper,rga-paper} \\
the host $\rgaRI$ of \cref{sec:rimp}: \rga\ extended by the strict
  rule-implication at a table $T$ &
  $T$ is computable on codes (\cref{thm:sri-tabre}), as the
  type-layer table of that section is &
  \cref{thm:sri-pgh} \\
\rga\ and \iga\ with their adoption rules (\cref{sec:pgfront}) & none &
  \cref{cor:pf-adopt} \\
\bottomrule
\end{tabular}
\end{center}
\thmnames{by row, \isn{rga.sgm\_rga\_proof\_grounded}, which composes the
soundness \isn{pg\_rga\_gsem\_sound} with the generic completeness
\isn{gs\_complete\_open} (\isn{rga.rga\_open\_iff} is the RGA paper's
certificate-only form of the same equivalence);
\isn{rga.sgm\_iga\_proof\_grounded}, whose equivalence is
\isn{rga.gi\_gwosr\_open\_iff}; \isn{sri\_tab\_rev.sgm\_noX\_pg}, and
\isn{rga.grk\_pg} at the type-layer table; \isn{pgf\_adr\_pg\_re},
\isn{pgf\_adi\_pg\_re}.  Enumerability, by row: \isn{rga\_entails\_re};
\isn{gi\_entails\_re}; \isn{sgm\_noX\_re}; \isn{pgf\_adr\_entails\_re},
\isn{pgf\_adi\_entails\_re}}{}
\smallskip

\noindent
The remarks after \cref{thm:sri-pgh} compare the definition with an
evaluation that is certificate-only in every clause.

\paragraph{The omega model.}  The \emph{omega model} $\Mw$ is the
classical partial model of \rga's language~\cite{gset-paper}.
Expressions are evaluated as programs over the natural numbers, and a
universal is true when every numeral instance is true, classically,
whether or not anything derives that.  The model is partial: some
sentences, the Liar among them, have no value in it.

\paragraph{The rule-by-rule form of soundness.}  The soundness half of
proof-groundedness has, for step relations on \rga's syntax, a
rule-by-rule form: the Isabelle locale \isn{gsem\_sound} assumes that
every step is a step of \rga\ or an extra step, and that each extra
step preserves truth in the certificate evaluation of open judgments
with well-formed hypotheses.  \rga\ and \iga\ are instances
(\isn{pg\_rga\_gsem\_sound}, \isn{gi\_gsem\_sound}; classical), and so
are the adoption systems of \cref{sec:pgfront}.  Three consequences of
the locale carry most uses of proof-groundedness: a derivable
disjunction has a derivable disjunct (the disjunction property), a
refuted universal has a refuted numeral instance (the witness
property; in standard terms the numerical existence property, stated
for refuted universals), and every theorem is true in the omega model
$\Mw$.  The locale is
stated over \rga's syntax, and its scope ends there: no instance of the
locale contains the steps of the host of \cref{sec:rimp} at a nonempty
table (\isn{sri\_host0.sri\_not\_gsem\_sound}; classical), because the
host's introduction rule concludes a rule-implication, which is not
well formed in \rga's language.  The host has the first two
consequences by a theorem of its own (\cref{thm:sri-cons}), and the
third for its theorems in \rga's language (\cref{thm:sri-pgh}).

\paragraph{Omega-grounded.}  A system is \emph{omega-grounded} when it
is sound for the omega model $\Mw$: every theorem is true there.  The
word says nothing more; in particular the two categories do not
exclude each other.  \rga\ and \iga\ are proof-grounded and
omega-grounded.  The host $\rgaRI$, at the tables named above, is
proof-grounded, and its theorems in \rga's language are true in the
omega model (\isn{sri\_sound.sri\_base\_omega\_true}; classical); the
omega model gives no value to a rule-implication, so the word
omega-grounded applies to the host through its theorems in \rga's
language only.  \oga\ is omega-grounded and not
proof-grounded.  That it is not follows from a HOL theorem with no
hypothesis on \oga\ (\cref{thm:oga-not-pg} in \cref{sec:pgfront:ati};
classical), whose proof uses \ati\ and does not use \oga's soundness
for the omega model.  In the rule-by-rule
form the fact is: for no choice of extra step is \oga's step relation
an instance of the locale \isn{gsem\_sound}
(\isn{ex\_oga\_not\_gsem\_sound}; classical).

\paragraph{$T$-grounded.}  The
third category used in this paper is relative to a classical theory
$T$.  A system is \emph{$T$-grounded} when it is sound
relative to a stated hypothesis about a structure of sets for $T$; every
theorem that uses the category names its hypothesis.  The set calculus
with its infinity package is \zfc-grounded in this sense, under each of
the hypotheses of \cref{sec:price}.  Being \zfc-grounded does not mean being
consistent relative to \zfc: each hypothesis with infinity implies the
consistency of \zfc\ (by HOL theorems and the assumed link of
\cref{rem:price-noinst}).  No theorem without a hypothesis makes the set
calculus with infinity omega-grounded.  Under the full model hypothesis, or under the
weak one, the closed theorems of the set calculus in \rga's language are
true in the omega model (\cref{thm:price-arith}), so for those
theorems the set calculus is omega-grounded under the hypothesis.
The category is not a viewpoint label: a consistency
theorem under a hypothesis is a classical claim with the hypothesis in
its statement.\footnote{The companion papers have a fourth category, which
this paper does not use: the Kripke-grounded systems, the Kripke
universes obtained by closing off a truth
term~\cite{iga-paper,gset-paper}.}

\paragraph{The set calculus.}  For the set calculus
itself no certificate evaluation is
mechanized, and nothing mechanized settles its disjunction property in
either direction.  That the set calculus at a tag set with infinity,
number induction and foundation is not proof-grounded is a theorem
with no model or consistency hypothesis, about every evaluation that
has the clauses above
at the universal, at disjunction and at negation, whatever clauses the
evaluation is given at the set formers (\cref{thm:one-not-pg};
classical).  At the other tag sets with set-level totality or with
infinity the same is argued or predicted, not proved
(\cref{sec:pgfront:argued}).  What a proof-grounded host can take is
the subject of \cref{sec:pgfront}.

\subsection{The set interface}
\label{sec:base:sets}

The set packages share one signature.  Sets are a second kind of value
beside numbers.  The judgment $a \jS$ asserts that $a$ denotes a set,
as $t\,\jnat$ asserts that $t$ denotes a number.  Set equality $a
\seq b$ and membership $x \smem a$ are binary formers, and the set
quantifier $\sall f$ is a constant applied to a family, as \rga's
$\mathbf A$ is, so that $\sall f$ says that $f \cdot x$ holds at every
set $x$.  The bounded quantifiers $\forall x \in a$ and $\exists x \in
a$, the inclusion $a \subseteq b$ and the existential $\sex$ are
derived notation.

A \emph{core} of twelve rules makes these formers behave: set equality
is reflexive at sets, symmetric, holds only between sets, and
substitutes in every well-formed body; set equality and membership
between sets are decided; a member of a set is a set; and the set
quantifier has introduction and elimination rules, and rules for its
negation, in the shape of \rga's rules for $\mathbf A$ with $x \jS$ in
place of $x\,\jnat$.  Everything else is a package, and each package
is a locale that assumes the rules of one principle and nothing else:
\begin{itemize}
\item extensionality (for sets $a$ and $b$, from $\sall\,\lambda z.\,(z
  \smem a \liff z \smem b)$ derive $a \seq b$), the empty set, pairs, unions and power sets,
  each a former with a set-typing rule and membership rules;
\item separation $\ssep(a, f)$, at a body $f$ decided at every member
  of $a$, and replacement $\srep(a, f)$, at a body $f$ that is a set at
  every member of $a$;
\item the \emph{bounded rule}: for a set $a$, $\forall x \in a.\, f\,x$
  is decided when $f$ is decided at every member of $a$;
\item \emph{set-level totality}: $\sall f$ is decided when $f$ is
  decided at every set, the set analog of \ati;
\item two forms of $\in$-induction: at a body decided at every set,
  from the induction step derived as one sentence $\sall\,\lambda x.\,
  ((\forall y \in x.\, f\,y) \limp f\,x)$; and at every body, as a
  rule, from a derivation of $f\,x$ under the hypotheses $x \jS$ and
  $\forall y \in x.\, f\,y$ at a fresh $x$;
\item \emph{choice}: when the calculus derives that a body $f$ is
  decided at every set and derives $\sex f$, that is, $\neg\sall\,
  \lambda x.\,\neg f\,x$, the choice former gives a set $\sch(f)$ and
  the calculus derives $f\,(\sch(f))$, in the same context;
\item \emph{conversion}: an expression that head-steps to a set is
  equal to it as a set;
\item infinity: a set $\somega$ containing $\semp$ and closed under
  $x \mapsto x \cup \{x\}$.
\end{itemize}
A \emph{system} is a bundle of packages, and a realization of a bundle
--- a concrete calculus that has the rules, or a classical model in
which they are sound --- is an interpretation of the bundle's locale.
A theorem proved once over a bundle holds at every realization.  The
translation theorem of \cref{sec:transl}, for instance, is proved over
the bundle with every package above except unrestricted
$\in$-induction, and instantiated at each tag set of the set calculus
that contains the packages it uses.  A new principle costs one locale
and, in the concrete calculus of \cref{sec:gzf}, one row of its rule
table.

\subsection{The hereditarily finite sets}
\label{sec:base:hf}

The first realization of the interface uses no new rule.  In every
generic calculus, Ackermann's coding makes a number $n$ the code of
the finite set of those $m$ whose binary digit $m$ in $n$ is
$1$~\cite{ackermann37widerspruchsfreiheit}; sethood is number typing,
set equality is number equality, membership is a computation on
numbers, and the set quantifier is \rga's $\mathbf A$.  The sets paper
proves, in the section ``The hereditarily finite sets at every
system''~\cite{gset-paper}, that this reading realizes the packages.

\begin{thm}[The set packages at the hereditarily finite codes; classical]
\label{thm:base-hf}
Every generic calculus realizes, at the hereditarily finite codes,
every package of \cref{sec:base:sets} except set-level totality and
infinity: the core, extensionality, the empty set, pairs, unions,
power sets, separation, replacement, the bounded rule, both forms of
$\in$-induction, choice and conversion.  Every generic calculus with
\ati\ realizes set-level totality as well.
\thmnames{\isn{hfR}, \isn{hfA} (sublocales over \isn{gcalc} and \isn{gcalc\_ati})}{From the sets paper.}
\end{thm}

\noindent
The hereditarily finite sets of an arithmetic calculus are one reading
of the interface among several, \emph{the hereditarily finite reading}.
\Cref{sec:price} meets two more constructions that
also concern finite sets but say different things.  \emph{The
hereditarily finite model} is a classical model
of the set calculus without infinity in HOL (Ackermann's coding on
HOL's natural numbers; \cref{thm:price-hf}).  \emph{The hereditarily
finite interpretation} is an interpretation, in one direction, of the set calculus without
set-level totality, infinity and set-valued recursion in every calculus
with \rga's rules (\cref{thm:price-rga}).

\section{The Grounded Set Calculus}
\label{sec:gzf}

The interface of \cref{sec:base:sets} describes packages; this section
fixes one concrete calculus that has them.  The calculus is a single
inductive entailment, parametric in a set of package tags, so that
a system is a tag set and an inclusion between systems is an
inclusion of tag sets.  The section's main facts are that the calculus
contains \rga\ and is monotone in the tag set (\cref{thm:gzf-mono}),
that with set-level totality a pure set formula is decided once its
free variables are sets (\cref{thm:gzf-pure}), and that derivability
at each tag set is recursively enumerable (\cref{thm:gzf-re}).  What
the calculus derives, and what its consistency rests on, are the
subjects of \cref{sec:transl,sec:price,sec:adopt}.

\subsection{The calculus}
\label{sec:gzf:calc}

The syntax extends \rga's by twelve operator constants, with codes
disjoint from \rga's: sethood, set equality, membership, the set
quantifier, the empty set, pairing, union, power set, separation,
replacement, the set $\somega$, and choice.  Every set former is one of
these constants applied to its arguments by \rga's application, so
substitution, binding and well-formedness are \rga's, extended to the
new codes.  The constants are inert: the calculus adds no head step,
and a former gets its meaning only from the rules about it.

\begin{defi}[The grounded set calculus]
\label{def:gzf}
The tags are the five values \PSati, \PNind, \PFound, \PInf\ and
\PRecS; each names one optional package.  For a set $\mathit{gp}$ of tags, the entailment
$\Gamma \vdash_{\mathit{gp}} c$ of the \emph{grounded set calculus at
$\mathit{gp}$} is the least relation closed under 85 rules:
\begin{enumerate}
\item \rga's 42 rules over the extended syntax, with number induction
  at bodies of \rga's own syntax only;
\item the twelve core rules of the set interface
  (\cref{sec:base:sets});
\item the untagged packages, present at every tag set:
  extensionality, the empty set, pairing, union, power set,
  separation at bodies decided on the bound set, replacement at bodies
  set-valued on the bound set, the bounded rule, $\in$-induction at
  decided bodies, global choice at decided bodies, and conversion;
\item one or more rules for each tag, present when the tag is in
  $\mathit{gp}$:
  \begin{itemize}
  \item \PSati: set-level totality, $\sall f$ decided when $f$ is
    decided at every set;
  \item \PNind: number induction at every body of the extended
    syntax, bodies that mention sets included;
  \item \PFound: $\in$-induction at every body, as a rule;
  \item \PInf: three rules making $\somega$ a set that contains
    $\semp$ and contains $x \cup \{x\}$ whenever it contains $x$ --- an
    inductive set, with no minimality rule;
  \item \PRecS: set-valued recursion, the equation $\mathbf R \cdot g
    \cdot h \cdot (\suc m) \seq h \cdot m \cdot (\mathbf R \cdot g
    \cdot h \cdot m)$ at a number $m$ when the right side is a set.
  \end{itemize}
\end{enumerate}
\thmnames{\isn{gzf\_ent}, \isn{gzf\_pkg}}{}
\end{defi}

\noindent
As in \rga, a formula is \emph{decided} when $\dec{\varphi}$, that
is, $\varphi \lor \neg\varphi$, is derivable (\cref{sec:base:rga}), and
a body is decided at the members of a set when every instance at a
member is.

Two features of the untagged part deserve emphasis.  First, choice is
not optional: the choice former $\sch$ is untagged, so every tag set
has a global choice operator at decided bodies.  Second, separation
and replacement are guarded in \rga's manner: separation has as a
premise that its body is decided at every member of the bound set,
and replacement that its body is a set there.  In both cases the guard
is a derivable judgment, the set-theoretic form of \emph{habeas quid}.
Classical logic is not assumed.  Double-negation elimination and
explosion are \rga's, and excluded middle is available exactly where
the decidedness certificate $\dec{\varphi}$ is derivable.

The named systems are tag sets.  The two design points are a
baseline, \gbase, and a stronger system, \gfull.
\begin{center}
\small
\begin{tabular}{@{}llll@{}}
\toprule
system & tag set & role & Isabelle name \\
\midrule
\gbase & $\{\PSati, \PInf\}$ & the baseline & \isn{gzf\_base} \\
\gfull & $\{\PSati, \PInf, \PNind, \PFound\}$ & the stronger design point & \isn{gzf\_full} \\
\gfullrecs & $\{\PSati, \PInf, \PNind, \PFound, \PRecS\}$ & \gfull\ with set-valued recursion & \isn{gzf\_full\_recs} \\
\gminus & $\{\PInf\}$ & \gbase\ without set-level totality & \isn{gzf\_minus} \\
\gbasefin & $\{\PSati\}$ & \gbase\ without infinity & \isn{gzf\_base\_fin} \\
\gfullfin & $\{\PSati, \PNind, \PFound\}$ & \gfull\ without infinity & \isn{gzf\_full\_fin} \\
\bottomrule
\end{tabular}
\end{center}
Set-valued recursion is in neither design
point.  Like every tag
set, \gminus\ has all the untagged packages, choice and $\in$-induction at
decided bodies among them.

\subsection{Numbers and sets}
\label{sec:gzf:values}

The calculus has two kinds of value, and its rules do not identify
them.  Numbers are \rga's: $t\,\jnat$, the numerals, and every \rga\
theorem verbatim.  Sets are the new kind: $a \jS$, with the formers
above.  No rule derives $a \jS$ from $a\,\jnat$ or the converse, and
no rule ties the members of $\somega$ to the numerals.  So the
infinity package adds an infinite set, but it does not make \rga's
numbers into members of it, and arithmetic facts about $\somega$ are
not arithmetic facts about numbers.\footnote{In the hereditarily
finite reading of \cref{sec:base:hf} sets are numbers; that is a
property of one reading, not of the calculus.}  No package of this
paper links the numerals to the members of $\somega$.  A defined term
does link them: at the tag sets with infinity,
number induction and foundation, a fixed-point term derivably sends
the numbers one to one onto the natural numbers of the type layer
read at sets, and through that term the calculus decides a number
universal whenever it derives every instance decided
(\cref{thm:gzf-ati}).

The calculus also has no constant for the collection of all sets.  This is
deliberate.

\begin{rem}[No universal set; argued: Russell's argument]
\label{rem:gzf-no-v}
If some expression $V$ had $V \jS$ derivable with every set a member,
then separation at the body $\lambda x.\,\neg(x \smem x)$, which is
decided at every member because membership between sets is decided,
would give a set $R$; the decided membership $R \smem R$ would then
derive both itself and its negation, hence $0 = 1$.  The calculus
therefore types as sets only the values of its formers, each warranted
by a rule.
\end{rem}

\subsection{What the tags select}
\label{sec:gzf:tags}

Each tag isolates one principle whose price differs from the rest.
Set-level totality is the principle that makes set formulas behave
classically; without it, the unbounded set quantifier is not shown
decided, and the translation of classical set theory loses the
decidedness on which its classical rules rest (\cref{sec:transl}).
Infinity is the one package that the hereditarily finite model of
\cref{sec:price} refutes, and it is the one package whose consistency
the paper proves only under a hypothesis.  Unrestricted $\in$-induction is
the familiar foundation schema as a rule.  Set-valued recursion
defines sets by recursion on numbers, and the translation of \zfc\
does not use it.

Number induction is a tag for a subtler reason.  \rga's own induction
rule, applied to bodies that mention sets, together with set-level
totality and infinity, is what lets the calculus derive the
consistency sentence of a proof checker for \zfc: the totality of a
satisfaction term for set formulas is an induction on the code of a
formula, and its body mentions sets (\cref{sec:adopt}).  The baseline
therefore keeps \rga's number induction at \rga's own bodies, and the
tag \PNind\ extends it to every body.  The separation makes the price
of that consistency sentence visible as one tag: \gfull\ has it, and
whether \gbase\ derives the same sentence is open.

\subsection{Elementary properties}
\label{sec:gzf:props}

Three properties of the calculus are used throughout.
First, adding tags loses no derivation, and the calculus contains
\rga.

\begin{thm}[Monotonicity in the tags, and \rga\ is contained; classical]
\label{thm:gzf-mono}
If $\mathit{gp} \subseteq \mathit{gq}$, every derivation at
$\mathit{gp}$ is a derivation at $\mathit{gq}$.  Every entailment of
\rga\ holds in the set calculus at every tag set.
\isastmt{gzf-ent-mono}
\isastmt{gzf-rga-embed}
\isalegend{\isn{gzf\_ent}~$\mathit{gp}$ is the entailment at the tag set $\mathit{gp}$, \isn{gzf\_le} is inclusion of tag sets, and \isn{prf\_derives.entails}~\isn{rga.derives} is \rga's entailment.}
\thmnames{\isn{gzf\_ent\_mono}, \isn{gzf\_rga\_embed}}{}
\end{thm}

\noindent
Second, set-level totality makes pure set formulas classical.  A formula is
\emph{pure} below $k$ when it is built from membership and equality
atoms between variables below $k$ by negation, disjunction and the set
quantifier.

\begin{thm}[Pure formulas are decided under set-level totality; classical]
\label{thm:gzf-pure}
At every tag set with \PSati, a formula pure below $k$ is decided in
every context that contains the hypotheses $v_i \jS$ for every
$i < k$.
\thmnames{\isn{gzf\_pure\_fm\_decided}}{}
\end{thm}

\noindent
The proof is an induction on the formula: atoms between sets are
decided by the core, negation and disjunction preserve decidedness,
and the set quantifier is decided by set-level totality applied to
the induction hypothesis under one more set-typed variable.\footnote{The
theorem is about pure set formulas only.  No theorem here compares the
arithmetic formulas that
the set calculus shows decided with those that \rga\ shows decided.
The set calculus does show arithmetic sentences decided by routes
through sets: at the tag sets of \cref{thm:adopt-con} it derives the
arithmetic consistency sentence $\ConS$ of \cref{sec:adopt:chk}, and
hence, by disjunction introduction, its decidedness.}

Third, derivability is effective at every fixed tag set.  The calculus is
equivalent to a calculus of proof lists over an explicit step
relation, and that step relation is primitive recursive.

\begin{thm}[Derivability is by proof lists and is enumerable; classical]
\label{thm:gzf-re}
For every tag set, context and conclusion, $\Gamma \vdash_{\mathit{gp}}
c$ holds exactly when some proof list of the step relation of the
calculus at $\mathit{gp}$ derives $c$ from $\Gamma$, with no
well-formedness premise.  For each fixed tag set, the set of coded
pairs $(\Gamma, c)$ with $\Gamma \vdash_{\mathit{gp}} c$ is recursively
enumerable in the mechanized sense: it is the set of the codes $x$
with $\mathit{sf}(x, y) \neq 0$ for some $y$, for a primitive
recursive function $\mathit{sf}$ of two arguments (in the
development's terms, the domain of the step function $\mathit{sf}$), a
$\Sigma_1$ definition.
\thmnames{\isn{gzf\_ent\_iff\_entails}, \isn{gzf\_ent\_re}; also the step relation \isn{gzf\_derives} and the predicate \isn{renp}}{Proof: Appendix~\ref{sec:app-sets:re}.}
\end{thm}

\noindent
In this paper \emph{recursively enumerable} always means this
mechanized notion (\isn{renp}), ``the mechanized sense'', which by
Kleene's normal form theorem~\cite{kleene43recursive}
is the usual one (a standard fact, not mechanized here).
The theorem gives the $\Pi_1$ reading of the consistency transfers of
\cref{sec:transl}: ``the set calculus at $\mathit{gp}$ does not derive
$0 = 1$'' is the statement that a set recursively enumerable in this
sense misses one code.\footnote{The tag set is a parameter of the
statement, so the theorem gives one enumeration per tag set,
thirty-two in all, not one uniform in the tag set.}  No proof checker
for the set calculus inside \rga\ is part of this paper, so the
theorem does not by itself make G\"odel's second theorem apply to the
set calculus.

\section{Classical Set Theory Translates In}
\label{sec:transl}

This section shows that the set calculus, once it has set-level
totality and infinity, derives the translation of every theorem of
classical set theory.  The first two subsections fix the precise
sense: the source is a coded proof calculus for \zf\ and \zfc, and the
translation maps its formulas to formulas of the set calculus,
connective by connective.  The theorems are classical: HOL theorems
about derivability in the source and in the target.  Their consequence
for consistency (\cref{cor:transl-con}) is a relative-consistency
statement: if the set calculus with these two packages does not derive
$0 = 1$, then the coded
\zfc\ calculus has no well-formed proof of a contradiction.
\Cref{sec:transl:assumed} lists what links the coded calculus to the
\zfc\ of the textbooks.

\subsection{The source calculus}
\label{sec:transl:source}

The source is a coded proof calculus for \zf\ and \zfc\ in the
relational first-order language: one binary atom for membership,
equality as a primitive, negation, disjunction and the universal
quantifier, no function symbols, and variables as the only terms.  The
calculus is classical natural deduction.  Its rules are the
hypothesis rule, reductio (from $b$ and $\neg b$ under the hypothesis
$a$, infer $\neg a$), double-negation elimination, the introduction and
elimination rules for disjunction, reflexivity, symmetry, transitivity
and substitution for equality, the introduction and elimination rules
of the universal and of the existential quantifier with de Bruijn
instantiation, simultaneous substitution of variables, weakening, and
an axiom rule.
The axioms are extensionality, pairing, union, power set, infinity,
foundation in its regularity form, the separation schema, the
replacement schema in its functional-relation form (not collection),
and, when a choice flag is set, choice in the transversal form: every
set of pairwise disjoint nonempty sets has a set meeting each of them
in exactly one element.  With the flag unset the axioms are \zf's,
with the flag set \zfc's (\isn{zf\_axiom}, in the theory
\isn{ZF\_Calculus}).

The calculus is used through \emph{well-formed proof lists}: a list
of judgments, each justified by a rule from earlier ones, in which
every judgment is well formed, so that every formula in it is built
from atoms between variables by negation, disjunction and the
quantifier (\isn{zz\_zwf\_prf}).  The theorems of the source in this
sense are the theorems of \zfc\ over well-formed formulas, by proofs
that stay within them.  This is a restriction on proofs, not on the
theory.  The coded rules apply to every expression of the coded
syntax, so that reflexivity, for instance, also gives
$(\neg v_0) = (\neg v_0)$, and the restriction excludes a proof that
passes through such an ill-formed expression on the way.  The finite
axioms are well formed, and so are the instances of the two schemas
at well-formed formulas.  Whether every well-formed theorem of the
unrestricted coded calculus has a proof that stays within well-formed
formulas is not proved here (\cref{sec:transl:assumed}).  The
contradiction of the source is $\neg(v_0 = v_0)$ at the empty context.

\subsection{The translation}
\label{sec:transl:tr}

The translation $\trz$ is the identity on variables, negation and
disjunction; it sends a membership atom to set membership, an equality
atom to set equality, and the source quantifier to the set quantifier,
$\trz(\forall\varphi) = \sall\,\lambda.\,\trz(\varphi)$; an expression
of any other shape, which no well-formed formula contains, goes to an
expression with no value (\isn{gz\_tr}).  The
classical connectives thus become \rga's grounded ones: classical
negation becomes grounded negation, and classical implication, $\neg
a \lor b$, becomes grounded material implication.  Nothing is weakened
by a double negation or a modal prefix, because at every tag set with
\PSati\ every translated formula is decided (\cref{thm:gzf-pure},
through the fact \isn{gz\_tr\_pure} that a translated well-formed
formula is pure).  This decidedness is where the classical rules come
from: reductio at a decided hypothesis and excluded middle at a decided
formula are \rga's rules.

The source's free variables range over sets, and the target must be
told so.  For a finite set $X$ of variable indices, write $S_X$ for
the context $\{v_i \jS \mid i \in X\}$.  The translation of a judgment
$\Gamma \vdash c$ holds in a target calculus when, for every finite
$X$ that contains the free variables of $\Gamma$ and $c$,
\[
  S_X \cup \trz[\Gamma] \;\vdash\; \trz(c).
\]

\begin{thm}[Well-formed proofs of \zfc\ translate into the set calculus; classical]
\label{thm:transl-embed}
At every tag set with \PSati\ and \PInf, and for either value of the
choice flag, the translation of every judgment of a valid well-formed
source proof list holds in the set calculus.  In particular every
closed theorem of \zfc\ over well-formed formulas, by proofs that stay
within them, translates to a theorem of the set calculus at every such
tag set.
\isastmt{gzf-zf-embed-closed}
\isalegend{the first two hypotheses are the two tags; the third and fourth say that $P$ is a valid proof list of the source calculus at the choice flag \isn{wac} and that it is well formed; the fifth, that $P$ contains the judgment $c$ at the empty context; the sixth, that $c$ is closed.  \isn{gz\_tr} is the translation, here at the set calculus's equality, membership and quantifier.}
\thmnames{\isn{gzf\_zf\_embed}, \isn{gzf\_zf\_embed\_closed}}{Proof: Appendix~\ref{sec:app-sets:transl}.}
\end{thm}

\noindent
The theorem is the instance at the set calculus of one theorem proved
over the bundle of packages that its proof uses (\isn{gzfW.gz\_zf\_embed}):
extensionality, the empty set, pairs, unions, power sets, separation,
replacement, the bounded rule, $\in$-induction at decided bodies,
choice, set-level totality, infinity and conversion.  Unrestricted
$\in$-induction, number induction at set bodies and set-valued
recursion are not among them, so \gbase\ and \gfull\ are both
instances (\isn{gzf\_base\_zf\_embed}, \isn{gzf\_full\_zf\_embed}).
The proof is an induction on the proof list.  The logical rules map
to \rga's rules and the set quantifier's rules, with reductio and
double-negation elimination justified by decidedness.  Each axiom's
translation is derived once: extensionality from the extensionality
package;
pairing, union and power set from their formers; infinity from
$\somega$; regularity from $\in$-induction at decided bodies;
separation from the separation former at the decided translated body;
choice from the global choice former; and replacement as described in
\cref{sec:transl:rep}.  The target's global choice is used in the
replacement case, so the translation of \zf\ without choice also uses
the target's choice; there is no tag set without choice into which it
could go.

A proof of the source contradiction translates to a derivation of
$0 = 1$, because $\neg(v_0 = v_0)$ translates to the refutation of a
reflexive set equality.  The contrapositive is the consistency
transfer.

\begin{cor}[A contradiction of the source gives one of the set calculus; classical]
\label{cor:transl-con}
At every tag set with \PSati\ and \PInf, a valid well-formed source
proof list containing the judgment $\neg(v_0 = v_0)$ at the empty
context gives a derivation of $0 = 1$ in the set calculus.  Hence if
\gbase\ (or \gfull) does not derive $0 = 1$, then no well-formed proof derives
$\neg(v_0 = v_0)$ in the coded \zf\ or \zfc\ calculus.
\isastmt{gzf-full-zf-consistency-transfer}
\isalegend{read as in \cref{thm:transl-embed}; \isn{gzf\_full\_ent} is the entailment of \gfull, and the conclusion says that no valid well-formed source proof list contains $\neg(v_0 = v_0)$ at the empty context.}
\thmnames{\isn{gzf\_zf\_consistency\_transfer}, \isn{gzf\_base\_zf\_consistency\_transfer}, \isn{gzf\_full\_zf\_consistency\_transfer}}{Proof: Appendix~\ref{sec:app-sets:transl}.}
\end{cor}

\noindent
The corollary is a relative-consistency statement proved in HOL; it
is not mechanized as a proof transformation in a weak arithmetic.  It
gives a lower bound on the consistency of the set calculus and no
upper bound, and it does not say that either system is consistent.
Its reading as a statement about the consistency of \zfc\ goes through
the links of \cref{sec:transl:assumed}.  Through
\cref{thm:transl-hilbert}, whose premise is the same, the consistency
of \gbase\ also gives the consistency of the coded Hilbert calculus,
read as that of \zfc\ by link~1 alone.

\paragraph{Without infinity.}
The same translation works at tag sets without \PInf\ for proofs that
never cite the axiom of infinity.

\begin{thm}[A contradiction of the source without infinity gives one of the set calculus; classical]
\label{thm:transl-fin}
At every tag set with \PSati, a valid well-formed proof list of the
source calculus without its infinity axiom that contains the judgment
$\neg(v_0 = v_0)$ at the empty context gives a derivation of $0 = 1$
in the set calculus.
\thmnames{\isn{gzf\_zf\_consistency\_transfer\_fin}, \isn{gzf\_zf\_embed\_fin}}{}
\end{thm}

\noindent
\Cref{sec:price} proves that no tag set without \PInf\ derives $0 = 1$,
so the theorem gives, in HOL and with no hypothesis, that the coded
calculus without infinity has no well-formed proof of the
contradiction (\cref{thm:price-fin}).

\paragraph{Without set-level totality.}
Set-level totality is what makes every translated formula decided.
Without it, the translation still works for the source proofs that
need decidedness only where it is available.  The variant is stated
over the bundle without set-level totality and a class $D$ of
formulas whose pure members are decided in the target at every
substitution of set-typed expressions for their variables (the locale
\isn{gzfW\_D}).

\begin{thm}[Translation without set-level totality, at a class of decided formulas; classical]
\label{thm:transl-dec}
Over the bundle with every package of \cref{thm:transl-embed} except
set-level totality, and a class $D$ of decided pure formulas, the
translation of every judgment of a valid well-formed source proof list
holds, provided that the list
\begin{enumerate}
\item uses reductio only at formulas whose translations lie in $D$;
\item cites separation only at matrices in $D$;
\item cites choice and foundation only when their decided parts lie in
  $D$; and
\item cites no instance of the replacement schema.
\end{enumerate}
The list may cite the axioms of extensionality, pairing, union, power
set and infinity freely.
\thmnames{\isn{gz\_zf\_embed\_dec}, in the locale \isn{gzfW\_D}}{}
\end{thm}

\noindent
What the theorem excludes is a replacement instance of the
\emph{source}; the proof still uses the target's replacement rules, in
the choice case.  The one mechanized instance of the class is the
class of all formulas at a tag set that has set-level totality
(\isn{gzfW\_D\_sati}).  At a tag set without \PSati, such as \gminus,
the theorem therefore says something only once a class of decided
formulas is given, and this paper constructs none, the class of the
bounded formulas included.

\paragraph{The hereditarily finite bridge.}
The translation also runs into the hereditarily finite sets of an
arithmetic calculus, where set-level totality is \ati.  Over the
bundle without infinity and with set-level totality and unrestricted
$\in$-induction, proofs that cite no infinity translate
(\isn{gz\_zf\_embed\_noinf}), and the bundle is realized at the
hereditarily finite codes of every calculus with \ati\
(\cref{thm:base-hf}; the instance \isn{gcalc\_ati.gz\_zf\_embed\_hf}).
At \oga\ this gives a closed form.

\begin{thm}[\zf\ without infinity in \oga, at the hereditarily finite sets; classical, each conclusion a derivation in \oga]
\label{thm:transl-hf}
Every closed theorem of \zf\ without infinity, by a well-formed proof,
for either value of the choice flag, is a derivation in \oga\ under
the hereditarily finite reading: its translation, with sets read as
Ackermann codes, is derivable in \oga.
\thmnames{\isn{oga.gz\_zf\_embed\_hf\_oga}, \isn{gcalc\_ati.gz\_zf\_embed\_hf}}{}
\end{thm}

\paragraph{Extra atoms.}
The translation theorem is also stated for a source language with
extra atoms and extra axioms (\isn{gzf\_gx\_embed},
\isn{gzf\_gx\_consistency\_transfer}).  Its hypotheses are obligations
on the set calculus itself: the translated extra atoms are decided at
set arguments, and each well-formed extra axiom's translation is
derivable.  \Cref{sec:adopt:truth} uses this form for two truth
theories.

\subsection{The Hilbert system}
\label{sec:transl:hilbert}

The source is a natural-deduction calculus, while textbook statements
of \zfc's consistency usually refer to a Hilbert-style
calculus~\cite{mendelson15mathematical}.  The development includes a
Hilbert calculus for the same relational language, with twelve rules
(\isn{gxh\_hil}): the four propositional schemas of Hilbert and
Ackermann~\cite{hilbert38grundzuge},
instantiation of a universal at a variable, distribution
of the quantifier over implication, vacuous quantification,
reflexivity of equality, substitutivity of equality at one argument
position of an atom, an axiom rule, modus ponens, and
generalization.  Generalization binds $v_0$, and the only terms are
variables.

\begin{thm}[The Hilbert calculus; classical]
\label{thm:transl-hilbert}
Every theorem of the Hilbert calculus is the last judgment, from no
hypotheses, of a well-formed proof list of the natural-deduction
source over the same axioms.  So a Hilbert derivation of a formula
and of its negation gives a well-formed natural-deduction proof of
$\neg(v_0 = v_0)$.  At every tag set with \PSati\ and \PInf, if no
proof list of the set calculus ends in $0 = 1$, then the Hilbert
calculus over the axioms of \zf\ (or \zfc) is consistent.
\thmnames{\isn{gxh\_simulation}, \isn{gxh\_contra\_simulation}, \isn{gxh\_zf\_consistency}}{}
\end{thm}

\noindent
The simulation runs one way, Hilbert into natural deduction, and this
is the direction that the consistency statement uses; the other
direction is among the links of \cref{sec:transl:assumed}.  The
theorem has no model hypothesis; its premise is the consistency of
the set calculus itself.

\subsection{What is assumed and not mechanized}
\label{sec:transl:assumed}

Three links between the coded source and the \zfc\ of the textbooks
are assumed, not proved.
\begin{enumerate}
\item \emph{Adequacy of the source.}  The coded axioms are meant to be
  the axioms of \zf\ and \zfc, and that they are is a matter of
  reading their de Bruijn definitions (printed in the theory
  \isn{ZF\_Calculus}), as it is for the coded Hilbert calculus of
  \cref{thm:transl-hilbert}, meant to be a standard Hilbert calculus
  over these axioms; the soundness and completeness of the coded
  natural-deduction calculus against classical first-order semantics
  are not proved.
\item \emph{Well-formed proofs.}  That every well-formed theorem of
  the unrestricted coded calculus has a proof whose judgments are all
  well formed (a conservativity statement) is a prediction, not a
  theorem.
\item \emph{The Hilbert link.}  The converse of the simulation of
  \cref{thm:transl-hilbert}, that the natural-deduction calculus derives
  nothing the Hilbert calculus does not, and the completeness of the
  Hilbert calculus for first-order semantics are standard
  facts~\cite{mendelson15mathematical}, not mechanized.
\end{enumerate}
Every theorem of this section is therefore about the coded calculi,
and its reading as a statement about \zfc\ goes through these links.
Not every conclusion uses every link.  The consistency of a tag set
with \PSati\ and \PInf\ gives the consistency of the coded Hilbert
calculus over the axioms of \zf\ or \zfc\ (\cref{thm:transl-hilbert}),
whose derivations consist of formulas only; read as the consistency of
\zfc, that form uses link~1 alone (\cref{rem:price-noinst}).  The
statements over well-formed natural-deduction proofs
(\cref{cor:transl-con,thm:price-fin,thm:adopt-exact}) use link~2 as well when they are read directly as statements about \zfc, and the
converse half of the exactness of the consistency sentence of
\cref{sec:adopt:exact}, from the consistency of \zfc\ to the truth of
that sentence, uses link~3.  Links~2 and~3 are otherwise used to read
\cref{thm:transl-embed} as a statement about every theorem of textbook
\zfc.

\subsection{The replacement case}
\label{sec:transl:rep}

Replacement is the hardest axiom to translate, and its proof shows how
the target's guarded formers combine (\isn{gz\_rep\_inst} over the
bundle; at the set calculus \isn{gzf\_rep\_inst}).  Let $\psi(x, y)$
be a pure formula with parameters typed as sets.  The translated
instance says: for every set $A$, if $\psi$ is functional on $A$,
\[
  \mathit{Fun}(A) \;\equiv\; \forall x\, \forall y\, \forall y'.\;
  (x \smem A \land \psi(x,y) \land \psi(x,y')) \limp y \seq y',
\]
then some set $B$ satisfies $\forall y.\,(y \smem B \liff \exists x.\,
(x \smem A \land \psi(x, y)))$, all quantifiers ranging over sets.
The derivation takes seven steps.
\begin{enumerate}
\item $\mathit{Fun}(A)$ is pure, hence decided
  (\cref{thm:gzf-pure}); this is what will allow the implication to be
  introduced at the end.
\item The \emph{domain} $D = \ssep(A, \lambda x.\, \exists y.\,
  \psi(x, y))$ is a set: its body is pure, hence decided at every
  member of $A$, which is the guard of separation.
\item On $D$ the body $\lambda x.\,\sch(\lambda y.\,\psi(x,y))$ is a set
  at every member: at a member $x$ of $D$ the body $\lambda y.\,
  \psi(x,y)$ is decided at every set and $\exists y.\,\psi(x, y)$ is
  derived, which together are the guard of choice.  So the \emph{image} $B = \srep(D, \lambda x.\,
  \sch(\lambda y.\, \psi(x, y)))$ is a set, by replacement.
\item It remains to show $\forall y.\,(y \smem B \liff \exists x.\,(x
  \smem A \land \psi(x,y)))$ at $B$, for an arbitrary set $y$.
\item From left to right: a member of $B$ is equal to
  $\sch(\lambda y.\,\psi(x,y))$ for some member $x$ of $D$; choice
  gives $\psi(x, \sch(\ldots))$, and substitution along the equality
  gives $\psi(x, y)$, with $x \smem A$ from separation.
\item From right to left: from $x \smem A$ and $\psi(x, y)$, the
  member $x$ is in $D$, choice gives $\psi(x, \sch(\ldots))$,
  functionality gives $y \seq \sch(\ldots)$, and replacement puts
  $\sch(\ldots)$, hence $y$, in $B$.
\item The implication from $\mathit{Fun}(A)$ to the existence of $B$
  is introduced at its decided antecedent, by \rga's restricted
  deduction rule.
\end{enumerate}
Each step consumes a guard that an earlier step discharges, and each
guard is a decidedness or sethood judgment; set-level totality supplies
the decidedness of the unbounded quantifiers in steps 1--3.  The proof
uses the target's choice former even though the source axiom
mentions no choice.

\section{The Price of the Set Packages: Soundness Relative to a Structure of Sets}
\label{sec:price}

The soundness of the set calculus is proved for a classical evaluation
semantics over a structure of sets, not for a semantics built from \rga\
alone, and with the infinity package the structure is a hypothesis.
The section's main results are the soundness of every tag set under
each model hypothesis (\cref{thm:price-sound}), with the truth in the
omega model of the closed arithmetic theorems
(\cref{thm:price-arith}), and the consistency, with no hypothesis, of
every tag set without the infinity package (\cref{thm:price-fin}); a
part of the calculus without that package is interpreted in \rga\
itself (\cref{thm:price-rga}).
\Cref{tab:hyp} lists the hypotheses and the one-way ladder between
them at a glance.  Every theorem in this section is classical.

\subsection{The evaluation semantics}
\label{sec:price:eval}

The semantics is parametric in a HOL type of \emph{sets} with a
membership relation and an interpretation of each former: the empty
set, pairing, union, power set, separation at a HOL predicate,
replacement at a HOL function, a choice function on HOL predicates,
and an element interpreting $\somega$.  A \emph{value} is either a
natural number or a set, and an \emph{environment} gives every
variable a value.  Evaluation is a pair of relations between an
environment, an expression and a result: a \emph{head} relation, which
records the shape an expression evaluates to (a $\lambda$, a partially
applied recursor or former), and a \emph{value} relation.  The clauses
for \rga's syntax are those of \rga's operational semantics; the
clauses for the formers use the parameters.  A separation expression
$\ssep(a, f)$ has as value the separation of $a$'s value at the HOL
predicate ``$f$ evaluates to true at this member'', a replacement
expression the replacement at the HOL function ``the value of $f$ at
this member'', and $a \jS$ is true exactly when $a$'s value is a set.
A judgment $\Gamma \vdash c$ is \emph{valid} when $c$ evaluates to
true at every environment at which every member of $\Gamma$ does.
Since $0 = 1$ evaluates to true at no environment, a calculus all of
whose derivations are valid does not derive it from no hypotheses.

The one-step operator of the evaluation is stated without recursion,
and the evaluation proper is a fixed point of it.  The development
uses the fixed point in two ways.  HOL's \emph{inductive} evaluation is
the least fixed point; leastness is used only through an induction
rule, at exactly four motives: determinacy, substitution in each
direction, and agreement with \rga's omega model on arithmetic.  An
\emph{abstract} evaluation is any pair of relations that is a fixed
point of the operator, functional, and invariant under substitution
in the value direction --- that is, one that assumes conclusions
of the leastness arguments in place of leastness.  These abstract
evaluations are the fixed points over which the soundness argument
runs.\footnote{The dependency check
\isn{GZS\_Check}, a test theory that computes at build time the facts
that a theorem's proof uses, tests that the soundness theorems at an
abstract evaluation rest on none of the listed leastness facts.  The
listed facts are the leastness assumptions of the least fixed point,
the induction rule derived from them, and the induction and case rules
of the inductive evaluation.}

\subsection{The hypotheses}
\label{sec:price:hyp}

Each hypothesis says that some HOL structure behaves like the domain
of all sets of a set theory.  This paper calls such a domain a
\emph{structure} (of sets) and keeps the word \emph{universe} for a
set closed under the set-forming operations, an element of a structure
(\cref{sec:univ}).  The hypotheses differ in where they demand the
set-theoretic laws; \cref{tab:hyp} lists them with the hypotheses of
\cref{sec:univ:sem} for structures with universes.  The Isabelle definitions
of the full model, abstract fixed-point and tier~2 hypotheses are
printed in full in \cref{sec:app-hyp}.

\begin{table}[t]
\centering
\footnotesize
\begin{tabular}{@{}p{0.15\linewidth}p{0.29\linewidth}p{0.15\linewidth}p{0.13\linewidth}p{0.18\linewidth}@{}}
\toprule
hypothesis (Isabelle locale) & where the set-theoretic laws are asked & implied by &
  instance constructed in HOL & expected instances \\
\midrule
full model (\isn{full\_zf\_model}) &
  separation, replacement and choice at every HOL predicate and
  function; membership well founded in HOL's sense; an inductive set &
  --- & none &
  up to isomorphism the $(V_\kappa, \in)$, $\kappa$ inaccessible
  (Zermelo): that each instance is one is partly mechanized
  (\cref{thm:univ-zermelo}), the converse cited, not mechanized \\
weak (\isn{gz\_wmodel}) &
  first-order laws outright; separation, replacement, choice and
  membership induction at the sections of the inductive evaluation &
  full model & none & those of the full model \\
abstract fixed point (\isn{gz\_fpmodel}) &
  the same, at the sections of an abstract evaluation &
  class tier~2; coincides with the weak one at the inductive evaluation & none &
  those of the full model \\
class, tier~1 and tier~2 (\isn{gzcm\_model1}, \isn{gzcm\_model2}) &
  the same laws as axioms about classes defined from the evaluation &
  full model (tier~1); tier~1 (tier~2) & none & those of the full model \\
\midrule
level $n$ (\isn{gtg\_modelN}; \cref{sec:univ:sem}) &
  abstract fixed point, and a chain of $n$ universes &
  universe-axiom hypothesis & none &
  $(V_\kappa, \in)$, $\kappa$ inaccessible with $n$ inaccessible
  cardinals below (prediction) \\
universe-axiom hypothesis (\isn{gtg\_modelA}; \cref{sec:univ:sem}) &
  abstract fixed point, and every element a member of a universe &
  --- & none &
  $(V_\kappa, \in)$, $\kappa$ an inaccessible limit of inaccessible
  cardinals (prediction) \\
\midrule
the forms without infinity (\isn{zf\_model\_core},
  \isn{gz\_fpmodel\_core}, \isn{gtg\_modelN\_core} and the like) &
  the same without the inductive set &
  --- &
  the hereditarily finite sets, for the forms without a universe
  (\cref{thm:price-hf}) & --- \\
\bottomrule
\end{tabular}
\caption{The model hypotheses at a glance.  The implications are those
  of \cref{thm:price-ladder} and \cref{sec:univ:sem}, each in one
  direction; ``those of the full model'' records that an instance of
  the full model hypothesis is an instance of the hypotheses that the
  full model implies, and says nothing about further instances.  The
  entries marked ``prediction'' are not proved, and
  \cref{thm:univ-zermelo} does not cover them
  (\cref{sec:univ:sem}); no instance of a hypothesis with infinity
  is constructed in HOL (\cref{sec:price:inst}).  At the level
  hypotheses with $n \ge 1$ the form without infinity has no
  constructed instance either (\cref{sec:univ:sem}).}
\label{tab:hyp}
\end{table}

\begin{itemize}
\item The \emph{full model} hypothesis (\isn{full\_zf\_model}) asks
  for extensional and well-founded membership, the empty set,
  pairing, union and power set, replacement at every HOL function and
  separation at every HOL predicate, a global choice function on HOL
  predicates, and an inductive set: one containing the empty set and
  closed under $x \mapsto x \cup \{x\}$.  The model without infinity
  (\isn{zf\_model\_core}) drops the inductive set.
  The hypothesis is second order.  Because separation and replacement
  hold at every HOL predicate and function, every subset of a set in
  HOL's sense is a set, and the power set of a set contains all of
  them; and membership is well founded in HOL's sense, which
  quantifies over every HOL predicate.  By Zermelo's
  quasi-categoricity theorem~\cite{zermelo30grenzzahlen}, in the
  standard set-theoretic semantics of HOL the instances of the
  hypothesis are, up to isomorphism, the structures $(V_\kappa, \in)$
  with $\kappa$ a strongly inaccessible cardinal.  One direction is partly mechanized: that every instance is a cumulative
hierarchy whose ordinals form a regular, uncountable, strong-limit
cardinal is a theorem (classical; \cref{thm:univ-zermelo}), and reading
it as an isomorphism with such a $(V_\kappa, \in)$ is argued there.  The
converse, that every such structure is an instance, is the standard
direction of Zermelo's theorem, cited and not mechanized.  Each instance is in particular a model of \zfc\ in
  the first-order sense.  No instance is constructed here
  (\cref{sec:price:inst}).
\item The \emph{weak} and \emph{abstract fixed-point} hypotheses
  (\isn{gz\_wmodel}, \isn{gz\_fpmodel}) ask only for first-order laws
  outright --- extensionality, the empty set, pairing, union, power
  set and the inductive set --- and for separation, replacement,
  choice and both forms of membership induction only at the classes
  that the evaluation itself defines, its \emph{sections}, where the
  full model asks for them at every HOL predicate and function.  A
  section is the class of the values $x$ (for separation, the members
  $x$ of a given set) at which a fixed expression $f$ of the calculus,
  applied to a variable that is assigned $x$, evaluates to true, while
  an environment fixes the values of the other variables.  Sections
  are not only the classes that set formulas define: an expression of
  the calculus may mention numbers, programs and the satisfaction term
  of \cref{sec:adopt}.  So these hypotheses ask, for instance, for
  replacement at classes defined through that term, and being a model
  of \zfc\ is not enough: at the least $\kappa$ for which $V_\kappa$
  is a model of \zfc\ the hypotheses fail (argued in
  \cref{sec:univ:sem}); whether some $\kappa$ that is not inaccessible
  gives an instance is not settled.  The weak
  hypothesis is stated at the inductive evaluation, the abstract one at
  any abstract evaluation; the two coincide at the inductive
  evaluation (\isn{gz\_gz\_wmodel\_bridge}).  The forms without
  infinity drop the inductive set (\isn{gz\_fpmodel\_core}).
\item The \emph{class} hypotheses (\isn{gzcm\_model2},
  \isn{gzcm\_model1}) state the same laws in the shape of axioms about
  classes.  Tier~2 assumes an abstract evaluation, comprehension for
  the classes defined quantifier-free from membership, equality and
  sections of the evaluation, and separation, replacement by a class
  function, choice and membership induction at classes.  Tier~1
  replaces the abstract evaluation by a fixed point that is least only
  against pairs of classes, and asks for comprehension at four pairs
  of motives of its own (\isn{gzcmMotE}).\footnote{They are not the
  four motives of the leastness arguments of \cref{sec:price:eval}:
  agreement with the omega model is not among them.}
  The class principles have the shape of class-theory axioms, but the
  classes they quantify over are defined from the evaluation, whose
  existence the hypothesis assumes; the comprehension is elementary
  only relative to that assumed evaluation.  No named class theory is
  shown to prove any of these hypotheses.
\end{itemize}

\subsection{The ladder}
\label{sec:price:ladder}

The hypotheses are ordered by implication, in one direction.

\begin{thm}[The ladder of hypotheses; classical]
\label{thm:price-ladder}
The full model hypothesis implies the weak hypothesis at the inductive
evaluation, and the tier~1 class hypothesis at the inductive
evaluation with the minimal families of classes.  Tier~1 implies
tier~2, and tier~2 implies the abstract fixed-point hypothesis.
\thmnames{\isn{gz\_wmodel\_of}, \isn{gzcm\_inst1}, \isn{gzcm\_tier2}, \isn{gzcm\_fpmodel}}{Proof: Appendix~\ref{sec:app-sets:ladder}.}
\end{thm}

\noindent
So the chain is
\[
  \text{full model} \;\Longrightarrow\; \text{class tier 1}
  \;\Longrightarrow\; \text{class tier 2} \;\Longrightarrow\;
  \text{abstract fixed point} \;\Longrightarrow\; \text{consistency},
\]
with the weak hypothesis beside the abstract one; the last arrow is
the soundness theorem of the next subsection.  No converse is
proved, and none of the hypotheses that the full model implies is
shown strictly weaker than it in HOL.

\subsection{Soundness}
\label{sec:price:sound}

Each hypothesis gives soundness at every tag set, by one rule
induction over the 85 rules of the calculus: each rule is valid in the
evaluation, and the laws of the hypothesis are used only in cases of
the set packages.

\begin{thm}[No contradiction under the model hypotheses; classical]
\label{thm:price-sound}
Under the full model hypothesis, under the abstract fixed-point
hypothesis, and under the tier~2 class hypothesis, no tag set derives
$0 = 1$; in the abstract case every derivation is valid.
\isastmt{gzf-sound}
\isalegend{\isn{full\_zf\_model}, applied to a structure's membership and operations, is the full model hypothesis, and \isn{gzf\_ent}~$\mathit{gp}$ is the entailment at the tag set $\mathit{gp}$.}
\thmnames{\isn{gzf\_sound}, \isn{gz\_fpmodel.gzf\_sound\_A}, \isn{gzcm\_sound2}; also \isn{gzf\_ent\_gzJW\_A}}{Proof: Appendix~\ref{sec:app-sets:soundness}.}
\end{thm}

\noindent
The weak and tier~1 forms are \isn{gzf\_sound\_w} and
\isn{gzcm\_sound1}.  In the vocabulary of \cref{sec:base:cat}, every
tag set of the set calculus, those with \PInf\ in particular, is
\zfc-grounded, relative to each of
these hypotheses: sound for the evaluation over a structure that the
hypothesis provides.

On the consistency side, the hypothesis is the whole of the price.
Every hypothesis covers every tag set, so the theorem does not
distinguish the tag sets.  The next two subsections do: no hypothesis
with infinity is instantiated, and every tag set without the infinity
package is consistent with no hypothesis (\cref{thm:price-fin}).

\paragraph{Arithmetic truth.}
Under the hypothesis, the arithmetic the set calculus derives is true.

\begin{thm}[Truth of the derived sentences of arithmetic, under the full model hypothesis; classical]
\label{thm:price-arith}
Under the full model hypothesis, every closed sentence of \rga's own
syntax that the set calculus derives at any tag set from no hypotheses
is true in \rga's omega model.
\thmnames{\isn{gzf\_arith\_true}}{}
\end{thm}

\noindent
The weak form \isn{gzf\_evalO.gzf\_arith\_true\_w} holds under the
abstract fixed-point hypothesis at an abstract evaluation that agrees
with the omega model on arithmetic, an assumption of its locale.  At
the inductive evaluation the agreement is a theorem, so there the weak
hypothesis is enough (\isn{gzf\_eval.gzf\_arith\_true\_w}).  The theorem applies
in particular to the consistency sentence of \cref{sec:adopt}: under
the full model hypothesis, which already provides a structure of sets,
that sentence is true in the omega model, and this adds nothing to
what the hypothesis provides.

\subsection{No instance with infinity is given}
\label{sec:price:inst}

None of the hypotheses with infinity is instantiated in HOL.  The one
structure of sets that the development constructs, the hereditarily
finite model, has no inductive set.

\begin{thm}[Ackermann's coding is a model without infinity; classical]
\label{thm:price-hf}
Ackermann's coding on HOL's natural numbers --- membership by binary
digit, the formers by finite-set encoding, choice by least element ---
satisfies the model hypothesis without infinity, with no premise.  It
has no inductive set, and it satisfies the weak hypothesis with
infinity at no interpretation of $\somega$.
\thmnames{\isn{hf\_model\_core}, \isn{hf\_no\_inf}, \isn{hf\_not\_wmodel}}{Proof: Appendix~\ref{sec:app-sets:hf}.}
\end{thm}

\noindent
The same structure satisfies the weak hypothesis without infinity at
every interpretation of $\somega$ (\isn{hf\_wmodel\_core}), and the
class hypotheses without infinity (\isn{gzcm\_hf\_model1\_core}).
The following remark argues that, unless \zfc\ is
inconsistent, no instance with infinity can be proved in HOL.

\begin{rem}[No instance with infinity in HOL; argued]
\label{rem:price-noinst}
Suppose that HOL proved an instance of one of the hypotheses with
infinity of \cref{sec:price:hyp}.
\begin{enumerate}
\item (HOL theorem.)  By the soundness theorem
  (\cref{thm:price-sound}, or its weak and tier~1 forms) no tag set
  would derive $0 = 1$, so no proof list of the set calculus at a tag
  set with \PSati\ and \PInf\ would end in $0 = 1$.
\item (HOL theorem.)  By the transfer to the Hilbert calculus
  (\cref{thm:transl-hilbert}) HOL would prove that the coded Hilbert
  calculus over the axioms of \zfc\ is consistent: no formula is
  derivable in it together with its negation.  The Hilbert calculus
  derives only formulas of its language, so the conservativity of
  well-formed proofs (link~2 of \cref{sec:transl:assumed}) is not used
  here.
\item (Assumed, not mechanized: link~1 of \cref{sec:transl:assumed}.)
  The adequacy of the source: the coded axioms are the axioms of \zfc\
  and the coded Hilbert calculus is a standard one, so that the
  calculus over these axioms is a presentation of \zfc\ and its
  consistency is the consistency of \zfc\ as usually coded.  The
  argument needs this link to be provable in HOL (or in \zfc), not
  merely true; it is a finitary syntactic fact about the coded
  definitions.
\item (Standard fact, not mechanized here.)  HOL, with its choice
  operator, is interpretable in a fragment of \zfc\ (Zermelo set
  theory with choice suffices), so a HOL proof of the consistency of
  \zfc\ gives a proof of it in \zfc.
\item (Standard fact, not mechanized here.)  By G\"odel's second
  incompleteness theorem~\cite{godel31uber}, \zfc\ does not prove its
  own consistency unless it is inconsistent.
\end{enumerate}
So, unless \zfc\ is inconsistent, no instance of a hypothesis with
infinity can be proved in HOL.  Steps 1 to~3 alone show that each of
these hypotheses implies the consistency of \zfc\ (by HOL theorems
and the assumed link), and why being \zfc-grounded does not mean being
consistent relative to \zfc.
\end{rem}

\subsection{Without infinity, outright}
\label{sec:price:fin}

The hereditarily finite model of \cref{thm:price-hf} makes the set
calculus without its infinity package consistent with no hypothesis.

\begin{thm}[No contradiction without infinity; classical]
\label{thm:price-fin}
No tag set without \PInf\ derives $0 = 1$.  No well-formed proof in the
coded \zf\ calculus without the infinity axiom, for either value of
the choice flag, derives $\neg(v_0 = v_0)$.
\isastmt{gzf-fin-consistent}
\thmnames{\isn{gzf\_fin\_consistent}, \isn{zf\_fin\_wf\_consistent}}{Proof: Appendix~\ref{sec:app-sets:hf}.}
\end{thm}

\noindent
The second statement follows from the first by
\cref{thm:transl-fin}; its reading as a statement about \zf\ without
infinity goes
through the links of \cref{sec:transl:assumed}.  The named systems \gbasefin, \gfullfin\ and
\gfullfin\ with \PRecS\ have the unconditional forms
\isn{gzf\_base\_fin\_consistent}, \isn{gzf\_full\_fin\_consistent} and
\isn{gzf\_full\_fin\_recs\_consistent}, and the class route gives the
same result again (\isn{gzcm\_hf\_fin\_consistent}).  Closed arithmetic
theorems of these tag sets are true in the omega model, again with no
hypothesis (\isn{gzf\_fin\_arith\_true}).

What the finite results drop is the three rules of the infinity
package, and nothing else.  They keep set-level totality, number
induction at every body (sound because numbers evaluate in $\snat$),
$\in$-induction in both forms, set-valued recursion, global choice,
separation, replacement, power set, the bounded rule and conversion,
together with all of \rga.  This is what a model of \zf\ without
infinity with standard numbers leads one to expect.

\subsection{The finite sets inside \texorpdfstring{\rga}{RGA}}
\label{sec:price:rga}

The hereditarily finite interpretation of \cref{sec:base:hf}, which is
not the model of \cref{thm:price-hf}, puts part of the set calculus
inside \rga\ itself.  Translate the extended syntax into \rga's by replacing each of
the twelve operator constants by a closed \rga\ expression: sethood by
number typing, set equality by number equality, membership by
Ackermann membership, the set quantifier by $\mathbf A$, the empty set
by $0$, and pairing, union, power set, separation, replacement and
choice by $\lambda$-wrappers of the corresponding hereditarily finite
constructions (\isn{gpg\_hft}).  The infinity constant also goes to
$0$, so the translation identifies expressions the calculus keeps
apart; at the tag sets below this is harmless, because their rules
never mention $\somega$.  Because every constant goes to a closed
expression, the translation commutes with substitution and sends head
steps to head steps.

\begin{thm}[The set calculus at tag sets within $\{\PNind, \PFound\}$ is interpreted in every calculus with \rga's rules; classical, each conclusion a derivation in the host]
\label{thm:price-rga}
At every tag set contained in $\{\PNind, \PFound\}$ --- so without
set-level totality, infinity and set-valued recursion --- the set
calculus is interpreted, in one direction, in every calculus with
\rga's rules at the hereditarily finite sets: every derivation of
$\Gamma \vdash c$ in the set calculus translates to a derivation of
the translated sequent in the host.  A derivation of $0 = 1$ in the
set calculus at such a tag set gives one in the host.
\isastmtLoc{gpg-hf-interp+1}
\isastmtLoc{gpg-hf-rel-consistent+1}
\isalegend{\isn{gcalc}~$\mathit{ent}$ says that $\mathit{ent}$ is the entailment of a calculus with \rga's rules (the host); \isn{gzf\_le}~$\mathit{gp}$~$\{\ldots\}$ says that the tag set is contained in $\{\PNind, \PFound\}$; and \isn{gpg\_hft} is the translation.}
\thmnames{\isn{gpg\_hf\_interp}, \isn{gpg\_hf\_rel\_consistent}}{}
\end{thm}

\noindent
The proof is one rule induction over all 85 rules: \rga's rules map
to themselves, number induction at every body included; the rules of
the core, of the untagged packages and of $\in$-induction at every
body map to derivations about the hereditarily finite wrappers; and
the rules of set-level totality, infinity and set-valued recursion are
excluded by the tag set.  The dependency check \isn{GPG\_Check2} tests
that none of its listed facts of arithmetic totality, of
omega-soundness, of \rga's soundness or consistency, and of a model
hypothesis or a model of the set calculus lies under the
interpretation itself.

The second statement is a relative-consistency statement proved in
HOL, as \cref{cor:transl-con} is, but it runs in the other direction:
if the host derives no $0 = 1$, neither does the set calculus at these
tag sets.  So it
bounds the consistency of these tag sets by that of the host, an upper
bound where the corollary gives a lower one.  At \rga, these tag sets
derive $0 = 1$ only if \rga\ does
(\isn{gpg\_hf\_rel\_consistent\_rga}), and with \rga's consistency it
follows that they do not (\isn{gpg\_hf\_consistent\_rga}); this is a
second route to a case of \cref{thm:price-fin}.

The interpretation goes one way, so it gives no disjunction property
for the set calculus and does not show these tag sets proof-grounded:
that would use the converse, that a host derivation of a translated
sequent comes from a derivation in the set calculus, and the converse
is not proved.\footnote{Because the translation collapses distinct
expressions, as noted above, a converse would have to be restricted to
expressions the collapse does not touch.}  What \cref{thm:price-rga}
establishes is that the consistency of these tag sets costs nothing
beyond the consistency of a proof-grounded host: the set calculus
without the packages for set-level totality, infinity and set-valued
recursion is free, in the sense of relative consistency.

\section{What the Set Packages Buy}
\label{sec:adopt}

The set packages have a price (\cref{sec:price}); this section shows
what they buy.  The set calculus
can talk about the satisfaction of set formulas, and with number
induction at set bodies it derives an arithmetic sentence that is true
exactly when the coded \zfc\ calculus has no well-formed proof of
$\neg(v_0 = v_0)$.  With set-level totality and number induction the
calculus derives the compositional clauses of satisfaction as closed
sentences.  Two truth theories over \zf\ translate in as well.  The main theorem of the section is a derivation in the set
calculus; the theorems that say what that derivation means are
classical.

\subsection{The satisfaction term}
\label{sec:adopt:sat}

Formulas of the source language of \cref{sec:transl} have numeric
codes, and an environment is a set that lists the values of the
variables, built by pairing; the $i$-th projection of an environment
$e$ is a set expression.  The \emph{satisfaction term} $\Sat(c, e)$ is
a fixed-point expression of the set calculus whose body reads the code
$c$ clause by clause: a membership atom between variables $i$ and $j$
becomes membership between the $i$-th and $j$-th projections of $e$,
negation and disjunction become the grounded connectives, and the
quantifier becomes the set quantifier over environments extended by
one set (\isn{zsx\_Sat}).  Its first property is that it agrees with
the translation of \cref{sec:transl:tr}, formula by formula.

\begin{thm}[The satisfaction term agrees with the translation; classical]
\label{thm:adopt-tarski}
At every tag set, for every well-formed formula $\varphi$ whose free
variables are among the first $n$, every well-formed context $\Gamma$,
every set $e$ and every list $t_0, \dots, t_{n-1}$ of expressions such
that $\Gamma$ derives that the $i$-th projection of $e$ equals $t_i$:
$\Gamma$ derives $\Sat(\quo{\varphi}, e)$ exactly when it derives
$\trz(\varphi)[t_0, \dots, t_{n-1}]$, and $\Gamma$ derives
$\neg\Sat(\quo{\varphi}, e)$ exactly when it derives the negation of
the latter.
\thmnames{\isn{sat\_gzf.sat\_tarski}}{Proof: Appendix~\ref{sec:app-sets:tarski}.}
\end{thm}

\noindent
The theorem is a schema of derived rules stated in HOL: for each
formula, a pair of equivalences between derivability statements, one
for each polarity.  It is not an object-level biconditional
$\forall e\,(\Sat(\quo{\varphi}, e) \liff \trz(\varphi))$.  It holds
with no tag, since its proof uses only the untagged packages.

The second property of the satisfaction term is totality, and the
proof uses two tags: set-level totality for the quantifier clause, and number induction at a body
that mentions sets, to run through all codes.

\begin{thm}[Satisfaction is decided; classical, a derived rule, the conclusion a derivation in \gzf]
\label{thm:adopt-tot}
At every tag set with \PSati\ and \PNind, in every well-formed context
that derives that a well-formed $c$ is a number and that $e$ is a set,
$\dec{\Sat(c, e)}$ is derivable.  This holds at every number $c$, including codes of
ill-formed or open formulas.  Read at variables $c$, $e$ under the
hypotheses $c\,\jnat$ and $e \jS$, the rule gives a derivation in the
set calculus at every such tag set.
\thmnames{\isn{sat\_gzf\_tot.sat\_TOT}, \isn{sat\_full\_TOT}}{Proof: Appendix~\ref{sec:app-sets:tot}.}
\end{thm}

\paragraph{The Tarski clauses as sentences.}
\Cref{thm:adopt-tarski} relates satisfaction to the translation one
formula at a time, in the metatheory.  With totality in hand, the set
calculus also derives the compositional clauses themselves, each as
one closed sentence that quantifies over all codes and all
environments.  Three conventions fix their reading.  Codes are
numbers, and the quantifiers over codes are \rga's quantifier over
numbers.  Environments are sets, and the quantifiers over them are the
set quantifier; for an arbitrary set $e$, write $e(i)$ for the $i$-th
projection of $e$, and $e \oplus x$ for the \emph{update} of $e$ by a
set $x$, the pair of $x$ and $e$, which puts $x$ at position~$0$ and
moves the old entries up by one, as the de Bruijn quantifier of the
source language requires.  And $a \leftrightarrow b$ stands for the
conjunction of the two implications $a \limp b$ and $b \limp a$ of the
calculus, each of which is introduced at a decided antecedent; no
biconditional connective is involved.

\begin{thm}[The compositional clauses of satisfaction; a derivation in \gzf]
\label{thm:adopt-clauses}
At every tag set containing \PSati\ and \PNind, the set calculus
derives from no hypotheses each of the following closed sentences, and
their conjunction:
\begin{enumerate}
\item \emph{membership}: for all numbers $i$, $j$ and every set $e$,
  $\Sat(\quo{v_i \in v_j}, e) \leftrightarrow e(i) \smem e(j)$;
\item \emph{equality}: for all numbers $i$, $j$ and every set $e$,
  $\Sat(\quo{v_i = v_j}, e) \leftrightarrow e(i) \seq e(j)$;
\item \emph{negation}: for every number $d$ and every set $e$,
  $\Sat(\dot\neg d, e) \leftrightarrow \neg\Sat(d, e)$;
\item \emph{disjunction}: for all numbers $a$, $b$ and every set $e$,
  $\Sat(a \mathbin{\dot\lor} b, e) \leftrightarrow \Sat(a, e) \lor
  \Sat(b, e)$;
\item \emph{the universal quantifier}: for every number $d$ and every
  set $e$, $\Sat(\dot\forall d, e) \leftrightarrow \sall x.\,\Sat(d, e
  \oplus x)$.
\end{enumerate}
Here $\quo{v_i \in v_j}$ and $\quo{v_i = v_j}$ are the codes of the
atoms, built from $i$ and $j$ by the code builders, and $\dot\neg$,
$\dot\lor$ and $\dot\forall$ are the code builders of negation,
disjunction and the quantifier, which binds index~$0$.  The clauses
carry no guard: $d$, $a$ and $b$ range over all numbers, whether or
not they code formulas, and $e$ over all sets.
\thmnames{\isn{zsx\_ax\_In}, \isn{zsx\_ax\_Eq}, \isn{zsx\_ax\_Neg}, \isn{zsx\_ax\_Or}, \isn{zsx\_ax\_All}, \isn{zsx\_ax\_Tarski}}{Proof: Appendix~\ref{sec:app-sets:clauses}.}
\end{thm}

\noindent
Each of the five sentences, and their conjunction, is a term defined
in HOL (\isn{satx\_axIn}, \isn{satx\_axEq}, \isn{satx\_axNeg},
\isn{satx\_axOr}, \isn{satx\_axAll}, \isn{satx\_axTarski}), closed and
well formed in the signature of the set
calculus (\isn{zsx\_ax\_closed}, \isn{zsx\_ax\_W}; classical); the
theorem is their derivability.  The
clauses hold at numbers that code no formula because the code
builders produce a number with the right head and the right
immediate parts whatever their arguments, and because totality
(\cref{thm:adopt-tot}) holds at every number; at such a number a
clause still relates the satisfaction of the built code to that of
the numbers it was built from.  For an arbitrary set $e$ the
projections $e(i)$ are sets but need not be entries of a list, which
is why the atomic clauses speak of projections and not of the values
of variables.

In the terms of the literature on axiomatic
truth~\cite{halbach11axiomatic}, the theorem says that the defined
term $\Sat$ satisfies, derivably in the set calculus with set-level
totality and number induction, the compositional clauses of a
satisfaction predicate for the coded language of membership and
equality with negation, disjunction and the universal quantifier, as
sentences quantified over all codes and all environments.  In that
sense $\Sat$ is a full satisfaction
class for that language inside the calculus.

Three things separate
this result from the satisfaction classes of the literature and from a truth
theory.  First, $\Sat$ is not a new predicate with axioms: it is a
defined fixed-point expression, the clauses are theorems about it,
and its totality, the decidedness of $\Sat(c, e)$ at every number and
every set, is the separate \cref{thm:adopt-tot}.  Second, the theorem states only the clauses.  Induction for formulas
that mention $\Sat$ is not part of it; it is a rule of the calculus,
number induction at every body, which the derivation of $\ConS$ uses
(\cref{sec:adopt:chk}).
Third, every clause uses both tags by this route, the propositional
clauses included, since each antecedent is decided through totality,
whose proof is a number induction with set-level totality in its
quantifier case.\footnote{That set-level totality is necessary for any
clause is not claimed.  The test theory \isn{SATX\_Check} checks that
the derivations use the rules of the two tags and none of the infinity
package, of tagged foundation or of set-valued recursion.}

\subsection{The node-guarded checker for \texorpdfstring{\zfc}{ZFC}}
\label{sec:adopt:chk}

A \emph{proof checker} for the coded source calculus is a primitive
recursive predicate on numbers, compiled to a closed expression of
\rga.  The development uses the checker framework of the companion
paper on G\"odel's theorems~\cite{goedel-paper}: a checker is given by
a table of rows, each row a primitive recursive test that a judgment
of a proof list is a correct step of one rule, and a code is accepted when
it codes a list of judgments every position of which fires some
row.

The checker for \zfc\ used here, $\ChkS$, has 26 rows: seventeen logical
rows (hypothesis, weakening, reductio, double-negation elimination,
the disjunction rules, the quantifier rules, equality, renaming,
existential introduction and elimination, substitution, and a row
for the trivial conclusions at variables), one row
for each of the closed axioms of extensionality, pairing, union, power
set, infinity and foundation, each recognizing exactly one code, rows
for the separation and replacement schemas, and a row for the axiom
of choice.  Every row is conjoined with a \emph{node guard}: every
hypothesis of the node is the code of a formula, and its conclusion is
the code of a formula or of a variable.  The checker is called
\emph{node-guarded} for these guards.\footnote{The Isabelle sources
call this checker \emph{strict}, whence the superscript and names such
as \isn{cz\_tblZFCS}.  The node guard is a test on proof nodes,
unrelated to the guard on product domains of the type layer
(\cref{sec:tcodes}).}  The checker without the infinity row is
$\ChkSfin$.

The consistency sentence is the arithmetic sentence
\[
  \ConS \;\equiv\; \mathbf A \cdot \lambda p.\;
  \neg\bigl(\mathrm{Valid}(p) \land p \neq 0 \land
  |\mathrm{hyps}(p)| = 0 \land \mathrm{concl}(p) = \quo{\neg(v_0 =
  v_0)}\bigr),
\]
where $\mathrm{Valid}$, $\mathrm{hyps}$ and $\mathrm{concl}$ are the
compiled primitive recursive tests: $p$ codes a list of proof nodes
every one of which fires a row of $\ChkS$, its root judgment has no
hypotheses, and its conclusion is the code of $\neg(v_0 = v_0)$.  In
words: no number codes a proof list accepted by the node-guarded checker
and ending in the code of $\neg(v_0 = v_0)$.  The sentence is closed,
well formed in \rga's own arithmetic signature, and of $\Pi_1$ shape:
one universal over numbers of a decided matrix.  It mentions no set.

\subsection{The consistency sentence is derived}
\label{sec:adopt:head}

\begin{thm}[The set calculus derives the consistency sentence of the \zfc\ checker; a derivation in \gzf]
\label{thm:adopt-con}
At every tag set containing \PSati, \PNind\ and \PInf, in particular
in \gfull, the set calculus derives $\ConS$ from no hypotheses.
\isastmt{cz-tblZFCS-ConE-at}
\isalegend{the conclusion is $\ConS$: the consistency sentence (\isn{ConOf}) of the checker at the table \isn{cz\_tblZFCS}, at the code \isn{cz\_badE} of $\neg(v_0 = v_0)$.}
\thmnames{\isn{cz\_tblZFCS\_ConE\_at}, \isn{cz\_tblZFCS\_ConE\_full}}{Proof: Appendix~\ref{sec:app-sets:con}.}
\end{thm}

\noindent
The idea of the derivation is the classical one, carried out inside
the calculus: a fold over an accepted list, by course-of-values number
induction on positions.  The body of the induction says of the
judgment at each position that at every environment, if its hypotheses
are satisfied then so is its conclusion, read through the satisfaction
term and its totality (\cref{thm:adopt-tot}); the body mentions sets,
which is where number induction at set bodies is used.  And $\neg(v_0
= v_0)$ is satisfied at no environment.  Each closed-axiom row is
discharged by the satisfaction of the axiom's translation, which the
translation's axiom-instance lemmas of \cref{sec:transl} supply.  The
rows of the separation and replacement schemas have arms of their own,
at an arbitrary formula code; there the calculus applies its own
separation and replacement instances at bodies that mention $\Sat$,
their decidedness premises discharged by the totality of $\Sat$ and by
set-level totality (\isn{cz\_sep\_Sat}, \isn{cz\_rep\_Sat}).  This is
the extended replacement that the classical argument of
\cref{sec:adopt:exact} uses.

The premise names the tags the derivation uses: set-level totality,
number induction and infinity.  It uses neither foundation at every
body (\PFound, which is in \gfull) nor set-valued recursion (\PRecS).
The derivation is built in the set calculus.  The dependency check
\isn{CX\_Check2} tests that no fact whose name contains ``sound'' or
``model'' lies under it, and none of three named facts used in the
proof of the truth reading of \cref{sec:adopt:exact}.\footnote{The
three facts are \isn{rga\_provable\_omv} (a theorem of \rga\ is true
in the omega model), \isn{ir\_disj\_prop} (\rga's disjunction
property) and \isn{omv\_all\_of\_instances} (a universal all of whose
numeral instances \rga\ derives is true in the omega model).}
So the derivation uses no soundness theorem, no model hypothesis and
no fact about a model of the set calculus.  That it uses no other fact
about truth in \rga's omega model holds by reading the proofs; the
check tests the names given and no more.  Whether \gbase, which lacks number
induction at set bodies, derives $\ConS$ is open.  The analog without
infinity holds:

\begin{thm}[The consistency sentence of the checker without the infinity row; a derivation in \gzf]
\label{thm:adopt-con-fin}
At every tag set containing \PSati\ and \PNind, the set calculus
derives the consistency sentence $\ConSfin$ of the checker without the
infinity row, from no hypotheses.
\thmnames{\isn{cz\_tblFinCS\_ConE\_at}, \isn{cz\_tblFinCS\_ConE\_full\_fin}}{}
\end{thm}

\noindent
In particular \gfullfin, which derives no $0 = 1$ by a HOL theorem
with no hypothesis (\cref{thm:price-fin}), derives $\ConSfin$.

\subsection{What makes it a consistency statement}
\label{sec:adopt:exact}

$\ConS$ is one particular arithmetization.  What makes it a
consistency statement for the coded calculus is a classical theorem:
the checker is exact for the coded calculus, in both directions.

\begin{thm}[The checker and its consistency sentence are exact; classical]
\label{thm:adopt-exact}
Every valid well-formed source proof list containing the judgment $c$
at the empty context gives a number $L$ at which \rga\ derives that
the checker accepts $L$ with conclusion $\quo{c}$.  For every
well-formed formula $c$, \rga\ derives acceptance of some number with
conclusion $\quo{c}$ exactly when $c$ has a well-formed proof in the
coded calculus, for either value of the choice flag.  At the
contradiction, with choice: \rga\ derives acceptance of some number
at $\quo{\neg(v_0 = v_0)}$ exactly when the coded \zfc\ calculus has a
well-formed proof of $\neg(v_0 = v_0)$, and $\ConS$ is true in \rga's
omega model exactly when it has none.
\isastmt{cz-tblZFCS-accept-iff}
\isastmt{cz-tblZFCS-true-iff}
\isalegend{the left side of the first display says that \rga\ derives that the checker accepts some numeral at the code \isn{cz\_badE} of $\neg(v_0 = v_0)$; \isn{gzthm}~True~$\{\}$~$c$ says that the coded \zfc\ calculus has a well-formed proof of $c$; and \isn{omv} at the value True is truth in the omega model, here of $\ConS$.}
\thmnames{\isn{cz\_chkS\_complete}, \isn{cz\_tblS\_accept\_iff}, \isn{cz\_tblZFCS\_accept\_iff}, \isn{cz\_tblZFCS\_true\_iff}}{Proof: Appendix~\ref{sec:app-sets:exact}.}
\end{thm}

\noindent
``Accepts'' here means that \rga\ derives the acceptance.  The codes
the checker accepts are annotated lists of rows, not literally the
source's proof lists, and besides the well-formed theorems the checker
accepts the trivial conclusions $v_w \lor \neg v_w$ at variable
payloads; the second statement is therefore restricted to well-formed
formulas $c$.  The general form of the last step is
\isn{cz\_ConOf\_true\_iffG}: for any checker and any closed target,
the consistency sentence is true in the omega model exactly when \rga\
derives acceptance at no numeral.
The proofs of the exactness theorems use \rga's own soundness and
consistency; the derivation of \cref{thm:adopt-con} does not use
\rga's soundness theorem, which the check described after that
theorem excludes by name.  The analog for the checker without infinity is
\isn{cz\_tblFinCS\_true\_iff}.

The truth reading is about the coded natural-deduction calculus over
well-formed proofs.  Its relation to textbook \zfc\ goes through the
links of \cref{sec:transl:assumed}.  The Hilbert simulation of
\cref{thm:transl-hilbert} gives one direction: an inconsistency of the
Hilbert calculus yields a well-formed natural-deduction proof of the
contradiction, so the truth of $\ConS$ implies the consistency of the
Hilbert calculus over the axioms of \zfc.  That composition is not
stated as one theorem; it composes HOL theorems
(classical).\footnote{It composes
\isn{gxh\_contra\_simulation}, the bridges \isn{gzder\_gx} and
\isn{zz\_xwf\_prf\_empty} between two presentations of the source
calculus and of its well-formed proofs, and \cref{thm:adopt-exact}.}
The converse is a standard fact, not mechanized.

Two standard facts, not mechanized here, place the result.  First, the system that derives
$\ConS$ is not \zfc.  Besides the set packages, it has a satisfaction
term for set formulas that it proves total (\cref{thm:adopt-tot}),
number induction at bodies that mention that term, and separation and
replacement at such bodies.  A theory with a
total satisfaction predicate for the language of its base theory, and
with the base theory's schemas extended to formulas that mention the
predicate, proves the
consistency of its base theory: every axiom is satisfied, every rule
preserves satisfaction, induction on the length of a proof carries
satisfaction to every line, and a contradiction is satisfied at no
environment.  Over \zf\ the schemas are separation and replacement,
and induction alone is not enough: with separation extended and
replacement not, the theory is conservative over
\zf~\cite[Theorem~20]{fujimoto12classes}.  The
derivation of \cref{thm:adopt-con} is that classical argument, run
inside a grounded calculus; nothing here is derived from G\"odel's
second theorem for \zfc.

The second standard fact concerns presentations.  What a consistency sentence
expresses depends on how the formula that it uses presents the
axioms: Feferman showed that for unnatural presentations of an axiom
set a theory can prove a sentence that is extensionally its own
consistency statement, while for the natural primitive recursive
presentations G\"odel's second theorem holds~\cite{feferman60arithmetization}.
The presentation that $\ConS$ uses is a primitive recursive checker
whose rows are direct tests of the rules and axioms of the coded
calculus (\cref{sec:adopt:chk}), and \cref{thm:adopt-exact} states
exactly what it accepts.  No other arithmetization of the consistency
of \zfc\ is compared with $\ConS$, inside \rga\ or outside it.

\subsection{The internal transfer}
\label{sec:adopt:transfer}

\Cref{thm:adopt-con} gives a second route from a contradiction of the source
to a contradiction of the set calculus.

\begin{cor}[A second route from a contradiction of the source; classical]
\label{cor:adopt-internal}
At every tag set containing \PSati, \PNind\ and \PInf, a valid
well-formed source proof list containing the judgment $\neg(v_0 =
v_0)$ at the empty context gives a derivation of $0 = 1$ in the set
calculus.
\thmnames{\isn{cz\_zf\_transfer\_internalS}, \isn{cz\_zf\_consistent\_of\_internalS}}{}
\end{cor}

\noindent
The proof instantiates $\ConS$ at the number that codes the proof, at
which \rga\ derives acceptance by \cref{thm:adopt-exact}, and explodes.
Like \cref{cor:transl-con}, it is a relative-consistency statement
proved in HOL; unlike that corollary, it uses \rga's soundness, through
\cref{thm:adopt-exact}.  The two routes are not
independent: they share the axiom lemmas of \cref{sec:transl}.  This
route has number induction among its premises, which the translation
transfer of \cref{cor:transl-con} does not; the form without infinity
is \isn{cz\_zf\_transfer\_internalS\_fin}.

\subsection{Truth theories}
\label{sec:adopt:truth}

The parametric form of the translation (\cref{sec:transl}, extra
atoms) carries two truth theories over \zf\ into the set calculus.
\begin{itemize}
\item The \emph{satisfaction-class formulation} SC$^+$: \zf\ or \zfc\
  over the language with a binary satisfaction atom, with
  compositional axioms for the atom, and separation and replacement at
  every formula of the extended language.  The target reads the atom
  as a satisfaction term over set-coded formulas, whose totality holds
  at every tag set with \PSati\ and \PFound\ as a derived rule
  (\isn{tc\_TOT\_gzf}; classical), a derivation in the set calculus
  at variables under their typing hypotheses.
\item The \emph{unary truth theory with set constants} TU: \zf\ or
  \zfc\ over the language with a unary truth atom, with truth axioms
  for it under the coding fixed by the development, again with
  separation and replacement at every formula of the extended
  language.
\end{itemize}

\begin{thm}[A contradiction of SC$^+$ or TU gives one of the set calculus; classical]
\label{thm:adopt-truth}
At every tag set containing \PSati, \PInf\ and \PFound, a valid
well-formed proof list of SC$^+$, or of TU, containing the judgment
$\neg(v_0 = v_0)$ at the empty context gives a derivation of $0 = 1$
in the set calculus.
\thmnames{\isn{tc\_SC\_consistency\_transfer}, \isn{tu\_truth\_consistency\_transfer}}{}
\end{thm}

\noindent
Both transfers come with their embedding forms (\isn{tc\_SC\_embed},
\isn{tu\_truth\_embed}), forms without infinity at \PSati\ and \PFound,
proof-list forms over the explicit step relation of
\cref{thm:gzf-re} (\isn{tc\_SC\_proves\_transfer},
\isn{tu\_truth\_proves\_transfer}), and Hilbert forms
(\isn{gxh\_tc\_transfer}, \isn{gxh\_tu\_transfer}).  Like the
translation theorem, they are HOL theorems about derivability, not
relative interpretations.  How these theories relate to the truth
theories of the literature is not mechanized.

\subsection{Which tag does what}
\label{sec:adopt:tags}

\Cref{tab:adopt-tags} collects the tags in the premises of each result
of \cref{sec:transl,sec:adopt}.\footnote{The table records premises,
not the rules that occur in a proof: some proofs, such as those of the
proof-list forms, run through a generic equivalence proved over all 85
rules, so a rule may occur in a proof whose theorem does not have its
tag as a premise.}

\begin{table}[ht]
\centering
\small
\begin{tabular}{@{}lccccc@{}}
\toprule
result & \PSati & \PNind & \PFound & \PInf & \PRecS \\
\midrule
translation of \zfc\ (\cref{thm:transl-embed}) & premise& --- & --- & premise& --- \\
translation without infinity (\cref{thm:transl-fin}) & premise& --- & --- & --- & --- \\
Tarski equivalences (\cref{thm:adopt-tarski}) & --- & --- & --- & --- & --- \\
totality of $\Sat$ (\cref{thm:adopt-tot}) & premise& premise& --- & --- & --- \\
Tarski clauses as sentences (\cref{thm:adopt-clauses}) & premise& premise& --- & --- & --- \\
$\ConS$ (\cref{thm:adopt-con}) & premise& premise& unused & premise& --- \\
$\ConSfin$ (\cref{thm:adopt-con-fin}) & premise& premise& --- & --- & --- \\
internal transfer (\cref{cor:adopt-internal}) & premise& premise& --- & premise& --- \\
SC$^+$ and TU (\cref{thm:adopt-truth}) & premise& --- & premise& premise& --- \\
\bottomrule
\end{tabular}
\caption{The tags in the premises of the main theorems of
\cref{sec:transl,sec:adopt}.  ``Premise'' means that the tag is a
premise of the theorem; ``unused'' means that the tag is present in
the named instance (\gfull) but not used by the derivation; a dash
means that the tag is not a premise.
Every result also holds at every larger tag set
(\cref{thm:gzf-mono}).}
\label{tab:adopt-tags}
\end{table}

\noindent
Set-level totality is in every row but one, that of the
metatheoretic Tarski equivalences: it is the package that
makes classical set reasoning available.  Number induction at set
bodies is what separates satisfaction and the consistency sentence
from the translation.  Unrestricted foundation is a premise only of
the truth theories, and set-valued recursion of none of these results.

\section{Universes for the Set Calculus}
\label{sec:univ}

The set calculus of \cref{sec:gzf} types as sets only the values of
its formers, and no former names a collection closed under all of
them (\cref{rem:gzf-no-v}).  This section adds such collections,
\emph{universes} in the sense of set theory: sets closed under the
set-forming operations, in the style of Grothendieck and
Tarski~\cite{trybulec90tarski}.  The addition is not a rule package.
A \emph{level} is a finite set of closed axioms placed in front of the
set calculus, and the family of levels, called \gtg\ for short (after
the Tarski--Grothendieck universes), is a definitional wrapper around
the calculus of \cref{def:gzf}.  The section's main results are that
inside a universe the calculus derives the relativization of each axiom
of \zfc\ with no set-level totality (\cref{thm:univ-zfc}), and that
every level is sound under a model hypothesis with universes
(\cref{thm:univ-sound}).

The section has five parts: the levels (\cref{sec:univ:levels}); what the
calculus derives inside a universe
(\cref{sec:univ:inside}); the hypotheses under which a level is sound,
and what a universe of a structure is (\cref{sec:univ:sem}); what
level~$0$ does not derive (\cref{sec:univ:nonder}); and a consistency
sentence that each level with a universe derives at the tags \PSati\
and \PNind, with what the sentence does and does not measure
(\cref{sec:univ:con}).  Proofs are in
Appendix~\ref{sec:app-univ}.

The limits of the section are stated with the theorems and collected
in \cref{sec:univ:not}; two of them hold throughout: no structure
with a universe is constructed (\cref{sec:univ:sem}), and what a level
derives about \zfc\ inside a universe is a schema, one derivation per
axiom instance.

\subsection{Levels: axioms in front of the calculus}
\label{sec:univ:levels}

The \emph{universe formula} $\Unv(u)$ is a formula of the pure
language of membership and equality with one free set variable
(Isabelle: \isn{gml\_Univ0}).  It is a conjunction of seven clauses:
$u$ is transitive; $u$ contains, with any two members, a set whose
members are exactly those two; $u$ contains, with each member $x$, a
set whose members are exactly the subsets of $x$; $u$ contains, with
each member, its union; $u$ contains, for each member $x$ and each set
of pairs that is a total functional relation from $x$ into $u$, the
range of that relation; $u$ has a member with no members; and $u$ has
an \emph{inductive} member, one that contains an empty set and is
closed under $y \mapsto y \cup \{y\}$.  The formula without the last
clause is $\UnvF(u)$ (\isn{gml\_UnivF}).  A set that satisfies
$\Unv$ is called a \emph{universe} below; the word describes a formula
that an expression satisfies, derivably or in a structure, and no
constant of the calculus.  It is to be kept apart from the whole domain of sets that a model
hypothesis assumes, which this paper calls a
\emph{structure} (\cref{sec:price:hyp}); a universe is one of a structure's elements.  The same formula reads the universe of the
type calculus $\Mu$ at sets (\cref{sec:tsets:univ}).

Two families of closed sentences are built from the universe formula.
Existential quantifiers are written $\sex$ and are, as everywhere in
the set calculus, negated universals of negations.
\begin{itemize}
\item For $n \ge 1$, the \emph{chain sentence} $\Ch{n}$ says that
  there are $n$ universes, each a member of the next:
  $\Ch{n} \equiv \sex u.\, Q_{n-1}(u)$, where $Q_0(u) \equiv \Unv(u)$
  and $Q_{k+1}(u) \equiv \Unv(u) \land \sex v.\,(u \smem v \land
  Q_k(v))$ (\isn{gtg\_Q}, \isn{gtg\_T}; in Isabelle the sentence
  $\Ch{k+1}$ is \isn{gtg\_T}~$k$).
\item The \emph{universe axiom} $\UA$ says that every set is a member
  of a universe: $\UA \equiv \sall x.\,\sex u.\,(x \smem u \land
  \Unv(u))$ (\isn{gtg\_A}).  It is the Grothendieck form of Tarski's
  Axiom~A.\footnote{Tarski's own axiom is stated for Tarski classes
  and implies choice.  The two forms are equivalent over \zfc, a
  standard fact that is not used here.}
\end{itemize}
Both are closed and well formed, and both are pure formulas in the
sense of \cref{thm:gzf-pure} (\isn{gtg\_pure\_T}, \isn{gtg\_pure\_A};
classical).  A chain sentence does not say that its universes are
distinct: ``$n$ universes'' means a membership chain of length $n$.

\begin{defi}[The levels]
\label{def:univ-levels}
The \emph{levels} are the natural numbers $0, 1, 2, \dots$ and one
further level $\lvA$; they are ordered as the numbers are, with
every level below or equal to $\lvA$.  The \emph{axiom
set} of level~$0$ is empty, that of level $n \ge 1$ is $\{\Ch{n}\}$,
and that of level $\lvA$ is $\{\UA\}$.  For a tag set $\mathit{gp}$
and a level $\ell$, the entailment $\Gamma \lent{\ell}{\mathit{gp}} c$
of the \emph{set calculus at level $\ell$} holds when the set calculus
at $\mathit{gp}$ derives $c$ from $\Gamma$ together with the axiom set
of $\ell$.
\thmnames{\isn{gtg\_lv}, \isn{gtg\_ax}, \isn{gtg\_ent}; also \isn{gtg\_le}}{}
\end{defi}

\noindent
A level adds no inference rule.  The levels are numbers of the
metatheory, not terms of the calculus: the chain of level $n$ is
written out as one sentence with $n$ nested existentials, and no
sentence that quantifies over the length of a chain is defined
(\cref{sec:univ:not}).

\begin{thm}[Level~$0$ is the set calculus, and the levels are monotone; classical]
\label{thm:univ-wrap}
Level~$0$ is the set calculus: the two entailment relations are equal
at every tag set.  Every derivation of the set calculus is a
derivation at every level.  The levels are monotone in the level and
in the tag set: if $\ell \le \ell'$ and $\mathit{gp} \subseteq
\mathit{gq}$, every derivation at level $\ell$ and tag set
$\mathit{gp}$ is one at level $\ell'$ and tag set $\mathit{gq}$.
Every rule package that the set calculus has at a tag set, every
level has at that tag set.
\thmnames{\isn{gtg\_zero\_eq}, \isn{gtg\_of\_gzf}, \isn{gtg\_mono}}{Proof: Appendix~\ref{sec:app-univ:levels}.}
\end{thm}

\noindent
The last sentence of the theorem stands for one HOL fact per locale of
rules: the level's entailment interprets the locale of \rga's rules
over the signature, the core of the set interface, each untagged
package, each tagged package at the tag sets that have its tag, and
the bundles that the translation of \cref{sec:transl} and the reading
of the type calculus at sets (\cref{sec:tsets}) consume.\footnote{In
  that order: \isn{gtg\_gcalc\_sig}; \isn{gtg\_gsetW}; one fact per
  untagged package; \isn{gtg\_sati}, \isn{gtg\_nind},
  \isn{gtg\_found}, \isn{gtg\_inf}, \isn{gtg\_recs}; and
  \isn{gtg\_gzfW}, \isn{gtg\_pib}, \isn{gtg\_gml\_nat}.  A bundle
  that is not among them would use its own one-line instance of the shift
  lemmas.}
So every theorem of the paper that is proved over one of these
locales holds at every level, at the tag sets that have the locale's
tags.  The reason is uniform.  For a calculus and a finite set of
closed well-formed formulas, the theory \isn{GTG\_Shift} proves one
shift lemma per rule locale: derivability from the formulas together
with the context satisfies the locale if the calculus does.  The only
rules that are not instances of themselves at the enlarged context
are those that change the context, and closedness makes each of those
commute with the enlargement.\footnote{What the wrapper does not
  provide is an induction principle over derivations with the
  universe axiom as a primitive case, as a separately generated
  inductive calculus would.}

Monotonicity in the level rests on derivations in the set calculus
at every tag set, with no tag used: a chain sentence derives every
shorter one (\isn{gtg\_T\_mono}), and the universe axiom derives
every chain sentence (\isn{gtg\_A\_T}) and gives, for every expression
that is derivably a set, a universe that has the expression as a
member (\isn{gtg\_A\_rule}).

Every level above level~$0$ derives the translation of the source
calculus's axiom of infinity (\cref{sec:transl:source}), at every tag
set and every well-formed context (\isn{gtg\_ent\_zf\_inf}; a
derivation at the level).  The witness is the inductive member that
the seventh clause of the universe formula asserts
(\isn{gtg\_inf\_of\_Univ0}).  This is not the infinity package: the
three rules of the constant $\somega$ are rules of the calculus only
at tag sets with \PInf, and the derivation uses none of them.

\subsection{Inside a universe}
\label{sec:univ:inside}

Recall the source language of \cref{sec:transl:source}, the relational
language of \zf, and its translation $\trz$ into the set calculus.
For a source formula $\varphi$ and a variable index $k$, the
\emph{relativization} $\rlz{\varphi}{k}$ of $\varphi$ to the variable
$v_k$ bounds every quantifier of $\varphi$ by $v_k$: it replaces each
$\forall x.\,\psi$ by $\forall x.\,(x \in v_k \limp \psi)$, with the
index of the bounding variable shifted under each binder
(\isn{gtg\_rz}).  Since the existential is the negated universal of
the negation, an existential quantifier becomes an existential
bounded by $v_k$.  Write $\rlz{\varphi}{U}$ for the translation
$\trz(\rlz{\varphi}{k})$ with the set expression $U$ substituted for
$v_k$.

The translation of a relativized formula contains only bounded set
quantifiers.  The set calculus decides a bounded quantifier by the
bounded rule, an untagged package (\cref{sec:base:sets}), so a
relativized formula is decided with no set-level totality.

\begin{thm}[Relativized formulas are decided; classical, a derived rule]
\label{thm:univ-dec}
For every well-formed source formula $\varphi$, every index $k$,
every well-formed context $\Delta$ and every substitution $\sigma$
that sends each free variable of $\rlz{\varphi}{k}$ to an expression
that $\Delta$ derives to be a set, $\Delta$ derives
$\dec{\sigma(\trz(\rlz{\varphi}{k}))}$.  The theorem is stated in
the locale \isn{gml\_pib} of the untagged packages that the reading of
the type calculus uses (extensionality, the empty set, pairing, union,
power set, separation, replacement, the bounded rule and conversion),
and holds in every calculus that has them, in particular in the set
calculus at every tag set and every level.
\thmnames{\isn{gtg\_rz\_dec}}{}
\end{thm}

\noindent
Compare \cref{thm:gzf-pure}: an unrelativized pure formula is decided
at tag sets with \PSati, and the proof uses set-level totality at each
quantifier.  Here the atoms are decided by the core, as there, and
each quantifier by the bounded rule.  A relativized formula and the
formula itself agree where the bounding set is transitive and contains
the parameters, for formulas all of whose quantifiers are bounded:
the two are interderivable, and so are their negations
(\isn{gtg\_zd0\_abs4}; classical, a derived rule, with no decidedness
used).  A universe that is a member of a universe satisfies, in the
larger one, the relativization of the universe formula
(\isn{gtg\_Univ0\_down}; a derived rule); the proof passes through a
class of formulas built from bounded ones by conjunction, disjunction,
implication with a bounded antecedent, bounded quantifiers and
unbounded universal quantifiers, each of which goes down to a
transitive set.

\paragraph{The axioms of \zfc\ inside a universe.}
The \emph{\zfc\ family} is the following set of closed source
sentences (\isn{gtg\_zfcax}): the six closed axioms of
extensionality, pairing, union, power set, infinity and foundation;
for every well-formed source formula $\varphi$ and every number $m$
of parameters, the universal closure over the parameters of the
separation axiom at $\varphi$ and of the replacement axiom at
$\varphi$, in the functional-relation form; and the axiom of choice in
the transversal form.  They are the axioms of the coded calculus of
\cref{sec:transl:source}, with one presentational difference: in a
schema instance the formula $\varphi$ does not mention the bound set
or the set whose existence is asserted, which loses nothing, since
either can be passed to $\varphi$ as a parameter (a standard fact, not
mechanized).

\begin{thm}[A universe satisfies the axioms of \zfc, relativized to it; classical, a schema of derived rules]
\label{thm:univ-zfc}
Let $\Delta$ be a well-formed context and $U$ an expression such that
$\Delta$ derives $U \jS$ and $\Unv(U)$.  Then for every axiom
$\mathit{ax}$ of the \zfc\ family, $\Delta$ derives the relativization
$\rlz{\mathit{ax}}{U}$.  In particular $\Delta$ derives the
relativization to $U$ of separation and of replacement for every
well-formed source formula, and of choice.  No rule of set-level
totality, of the infinity package or of tagged foundation is used.
The theorem is stated in a locale of untagged packages
(\isn{gtg\_pibC}: the packages of \isn{gml\_pib}, $\in$-induction at
decided bodies, and choice), which the set calculus meets at every
tag set and every level; replacement is
proved in \isn{gml\_pib} alone, and choice in \isn{gml\_pib} with the
choice package (\isn{gtg\_pibCh}).
\thmnames{\isn{gtg\_univ\_zfc}, \isn{gtg\_rel\_rep}, \isn{gtg\_rel\_ac}; also \isn{gtg\_pibC\_ent}}{Proof: Appendix~\ref{sec:app-univ:inside}.}
\end{thm}

\noindent
The theorem is one derivation per axiom instance.  It is not one
derived sentence saying that $U$ is a model of \zfc: the family is
infinite, and the theorem quantifies over it in HOL.  One sentence
for the whole family would quantify over codes of formulas, as the
satisfaction term of \cref{sec:adopt:sat} does, and no such sentence
about a universe is mechanized (\cref{sec:univ:not}).

This is a price statement in the paper's sense.  Unrelativized,
the calculus's separation former asks for a body that is decided at
every member of the bound set, and replacement for a body that is
set-valued there (\cref{def:gzf}).  The translation of \zfc\ obtains that
decidedness from set-level totality (\cref{thm:transl-embed}), or,
without \PSati, from an assumed class of decided formulas, and then
with no instance of the replacement schema (\cref{thm:transl-dec}).
Inside a universe, both schemas hold for every well-formed source
formula at every tag set, because \cref{thm:univ-dec} supplies the
decidedness.  The comparison is between the hypotheses of mechanized
theorems: that set-level totality is necessary for the unrelativized
schemas is not proved.

Two details of the derivations differ from the translation of
\cref{sec:transl}.  Relativized replacement uses no choice: the image
is the range of a graph that separation builds inside $U$, obtained
from the universe formula's own replacement clause
(Appendix~\ref{sec:app-univ:inside} works the case), whereas the
unrelativized replacement of \cref{sec:transl:rep} uses the global
choice former.  And the derivations of the \zf\ cases use no choice
rule at all; only the choice case does.  ``No choice'' is a statement
about those derivations: the calculus behind every level still has
its global choice former (\cref{sec:gzf:calc}).

\paragraph{At the levels.}
A level with a universe derives, as one sentence per instance, that
some universe satisfies what \cref{thm:univ-zfc} gives.
For a closed source sentence $\mathit{ax}$, let
$\mathsf{RM}_k(\mathit{ax})$ be the source sentence $\exists u.\,
(\srcU(u) \land \rlz{\srcCh{k+1}}{u} \land \rlz{\mathit{ax}}{u})$,
where $\srcU$ and $\srcCh{k+1}$ are the universe formula and the chain
sentence written in the source language, whose translations are
$\Unv$ and $\Ch{k+1}$ (\isn{gtg\_cUniv0}, \isn{gtg\_cT},
\isn{gtg\_cRM}; the translation identities are \isn{gtg\_tr\_cUniv0}
and \isn{gtg\_tr\_cT}).  Let $\mathsf{RM}(\mathit{ax})$ be the same
without the chain conjunct (\isn{gtg\_cRM1}).

\begin{thm}[At the levels $n \geq 1$, each axiom instance is satisfied by some universe; a derivation in the set calculus at the named level]
\label{thm:univ-top}
For every axiom $\mathit{ax}$ of the \zfc\ family, every tag set and
every context: level $k+2$ derives $\trz(\mathsf{RM}_k(\mathit{ax}))$,
the sentence that some universe satisfies, relativized to it, both
the instance $\mathit{ax}$ and the chain sentence for $k+1$ universes;
and level~$1$ derives $\trz(\mathsf{RM}(\mathit{ax}))$, the sentence
that some universe satisfies the relativized instance.
\thmnames{\isn{gtg\_ent\_top\_models\_c}, \isn{gtg\_ent\_univ\_models\_c}}{}
\end{thm}

\noindent
The witness is the top universe of the level's chain: the level's
axiom is opened by existential elimination, the top universe satisfies
the relativized chain sentence for the universes below it, and
\cref{thm:univ-zfc} gives the instance.  The theorem is again one
sentence per instance: each sentence carries its own existential, so
the theorem does not say that one universe satisfies every instance.
It is not a consistency statement, of \zfc\ or of any level
(\cref{sec:univ:not}).  The same derivation
works for any closed source sentence whose relativization is derivable
in every universe (\isn{gtg\_T\_rel\_gen}, \isn{gtg\_T0\_rel\_gen};
derived rules).

\subsection{Structures with universes}
\label{sec:univ:sem}

Every theorem of this subsection is classical.  The hypotheses extend
those of \cref{sec:price:hyp} by one assumption on the membership
relation of the structure, stated through the Tarski truth of pure
formulas (\isn{gml\_psat}, the satisfaction relation of
\cref{sec:tsets:univ}) and the universe formula at variable~$0$
(\isn{gml\_uZ}):
\begin{itemize}
\item the structure has a \emph{chain of $n$ universes}: elements
  $U_0, \dots, U_{n-1}$ at each of which the universe formula is true,
  with $U_i$ a member of $U_{i+1}$ (\isn{gtg\_chain});
\item the structure satisfies the \emph{universe axiom}: every element
  is a member of an element at which the universe formula is true
  (\isn{gtg\_axA}).
\end{itemize}
\noindent
The \emph{level-$n$ model hypothesis} is the abstract fixed-point
hypothesis of \cref{sec:price:hyp} together with a chain of $n$
universes (the locale \isn{gtg\_modelN}); its form without infinity
replaces the fixed-point hypothesis by the one without the inductive
set (\isn{gtg\_modelN\_core}); the \emph{universe-axiom hypothesis}
is the fixed-point hypothesis together with the universe axiom
(\isn{gtg\_modelA}).  At $n = 0$ the chain is empty and the hypothesis
is the fixed-point hypothesis itself (\isn{gtg\_modelN\_0}).  At
$n = 1$ it is the hypothesis of the theorem on the one universe of the
type calculus, \cref{thm:ts-univ} (\isn{gtg\_chain\_1\_iff}, a fact of the locale
\isn{gzf\_evalA} of an abstract evaluation).
The universe-axiom hypothesis gives the level-$n$ hypothesis for every
$n$ (\isn{gtg\_modelA\_N}), by iterating a function that sends each
element to a universe containing it; the function is obtained by HOL's
choice principle.

\begin{thm}[No contradiction under the level hypotheses; classical]
\label{thm:univ-sound}
Under the level-$n$ model hypothesis, every derivation at a level
$\ell \le n$, at any tag set, is valid in the evaluation, and no such level derives $0 = 1$.  Under the
universe-axiom hypothesis, the same holds at every level.  With no
hypothesis, level~$0$ derives no $0 = 1$ at tag sets without \PInf.
\isastmt{gtg-consistent-N}
\isastmt{gtg-consistent-A}
\isalegend{\isn{gtg\_modelN}~\ldots~$n$ and \isn{gtg\_modelA}~\ldots, applied to a structure's membership, operations and evaluation, are the level-$n$ model hypothesis and the universe-axiom hypothesis; \isn{gtg\_ent}~$\mathit{gp}$~$\mathit{lv}$ is the entailment at the tag set $\mathit{gp}$ and the level $\mathit{lv}$, and \isn{TwN}~$n$ is level $n$.}
\thmnames{\isn{gtg\_sound}, \isn{gtg\_consistent\_N}, \isn{gtg\_consistent\_A}, \isn{gtg\_zero\_fin\_consistent}; also \isn{gtg\_ent\_gzJW}}{}
\end{thm}

\noindent
The proof adds one step to the proof of
\cref{thm:price-sound}: the level's axioms are closed, and under the
hypothesis each is true at every environment (\isn{gtg\_T\_true},
\isn{gtg\_A\_true}), so validity at the context enlarged by the axioms
gives validity at the context.  At tag sets without \PInf\ the
hypothesis without infinity suffices (\isn{gtg\_consistent\_N\_fin}).
That form is still conditional for $n \ge 1$: the chain clause uses
the full universe formula, whose seventh clause asks for an inductive
member, so the hereditarily finite model of \cref{thm:price-hf} does
not satisfy it (\cref{thm:univ-nonder} shows more).  The last
statement of the theorem is \cref{thm:price-fin} read at level~$0$.
Under the level-$n$ hypothesis together with the agreement of the
evaluation with the omega model, the closed sentences of \rga's syntax
that a level $\ell \le n$ derives are true in the omega model
(\isn{gtg\_arith\_true}; the analog of the weak form of
\cref{thm:price-arith}).

No instance of the level-$n$ hypothesis with $n \ge 1$, or of the
universe-axiom hypothesis, is constructed, so no level above
level~$0$ is shown consistent outright.  Each of these hypotheses
contains a hypothesis with infinity of \cref{sec:price:hyp}, so by the
argument of \cref{rem:price-noinst} none can be proved in HOL unless
\zfc\ is inconsistent (argued, as that remark is).  In the vocabulary
of \cref{sec:intro}, each level is $T$-grounded, sound relative to a
stated hypothesis about a structure of sets, with $T$ the extension of
\zfc\ by the level's axiom (for level $\lvA$, Tarski--Grothendieck set
theory); as for \zfc, the name does not mean consistency relative to
$T$.  What the paper says about the instances of its model hypotheses
is in \cref{sec:price:hyp,sec:price:inst}.

\paragraph{The instances of the full model hypothesis.}
For the full model hypothesis of \cref{sec:price:hyp}, one half of the relation to
inaccessible cardinals is a partly mechanized argument: the theorem
below proves its content inside every instance, and the isomorphism is
argued after it.  In a structure, an
\emph{ordinal} is an element that is transitive and whose members are
transitive.  By recursion on membership, the \emph{rank} of a set is
the union of the successors $r \cup \{r\}$ of the ranks $r$ of its
members, and the \emph{level} at an ordinal $a$ is the union of the
power sets of the levels at the members of $a$.

\begin{thm}[Instances of the full model hypothesis are cumulative hierarchies; classical]
\label{thm:univ-zermelo}
In every instance of the full model hypothesis:
\begin{enumerate}
\item The ordinals of the structure, ordered by membership, form a
  cardinal that is regular, uncountable and a strong limit, in the
  sense of HOL's cardinal library: a well-order that is no longer than
  any well-order of the set of the ordinals; every cofinal set of
  ordinals has as many elements as there are ordinals; the order of
  the natural numbers is strictly shorter; and if a set of
  any HOL type has fewer elements than there are ordinals, so does its
  power set.
\item Every set has an ordinal as its rank and is a member of the
  level at the successor of its rank.  The members of the level at an
  ordinal $a$ are the sets whose rank is a member of $a$.  The members
  of the level at the successor of $a$ correspond one to one, each
  through the set of its members, to the subsets in HOL's sense of the
  set of the members of the level at $a$: to all of them.
\item Every universe of the structure (an element at which the
  universe formula is true) is the level at an ordinal $k$ such that
  the ordinals below $k$ form a cardinal as in part~1.
\item If the structure has a chain of $n$ universes, there are
  ordinals $k_0 \in \dots \in k_{n-1}$ as in part~3 whose levels are
  universes.  If the structure satisfies the universe axiom, then
  every ordinal is a member of an ordinal as in part~3 whose level is
  a universe; so the
  ordinals of the structure form a limit of cardinals as in part~1.
\end{enumerate}
\thmnames{\isn{full\_zf\_model.zqc\_full} (parts~1 and~2; the last clause of part~1 at sets of every type is \isn{full\_zf\_model.zqc\_full\_slim}, and \isn{zf\_model\_core.zqc\_slim\_any} for the cardinals of parts~3 and~4), \isn{full\_zf\_model.zqc\_universe} (part~3), \isn{full\_zf\_model.zqc\_chainN}, \isn{full\_zf\_model.zqc\_axA\_levels}, \isn{full\_zf\_model.zqc\_axA} (part~4); the step from the universe formula to closure under replacement at every HOL function is \isn{full\_zf\_model.zqc\_uZ\_gu}}{Session \isn{Hybrids\_Zermelo}, theory \isn{ZQC\_Bridge}.}
\end{thm}

\noindent
The proof is Zermelo's argument~\cite{zermelo30grenzzahlen}, carried
out inside an arbitrary instance; parts~1 and~2 use no universe.  The
theorem constructs no instance, and it states no isomorphism with a
structure $(V_\kappa, \in)$, because HOL has no type of all sets in
which to state one.  That reading is argued, for the standard
set-theoretic semantics of HOL, where the subsets in HOL's sense are
all the subsets.  There an instance, whose membership is extensional
and well founded, is isomorphic to a transitive set; by parts~1 and~2
that set is $V_\kappa$ for the cardinal $\kappa$ of part~1, which is
inaccessible; by part~3 its universes are sets $V_\lambda$ with
$\lambda < \kappa$ inaccessible; and by part~4 a chain of $n$
universes gives $n$ inaccessible cardinals below $\kappa$, and the
universe axiom makes $\kappa$ a limit of inaccessible cardinals.  So
every instance of the hypothesis of clause~(a) of part~5 of
\cref{thm:one}, the full model hypothesis with the universe axiom of
the structure, is up to isomorphism a structure $(V_\kappa, \in)$ with
$\kappa$ an inaccessible limit of inaccessible cardinals (argued from
the theorem).  That every such structure is an instance is a prediction.  No instance
is constructed, and none is provable in HOL unless \zfc\ is
inconsistent (argued; \cref{rem:price-noinst}).

\Cref{thm:univ-zermelo} does not cover the hypotheses of this
subsection, which ask for separation and replacement only at the
sections of the evaluation; clause~(b) of part~5 of \cref{thm:one}
runs under one of them.  For them no relation to inaccessible
cardinals is proved, and their expected instances are a prediction:
structures $(V_\kappa, \in)$ with $\kappa$ inaccessible, with $n$
inaccessible cardinals below $\kappa$ for the level-$n$ hypothesis, and
with $\kappa$ an inaccessible limit of inaccessible cardinals for the
universe-axiom hypothesis.

That $V_\kappa$ is a model of \zfc\ is not enough (argued): the
hypotheses ask for replacement at every section of the evaluation, and
through the satisfaction term of \cref{sec:adopt:sat} a section can
use truth in $V_\kappa$.  At the least $\kappa$ for which $V_\kappa$
is a model of \zfc, the map that sends $n$ to the least $\alpha$ with
$V_\alpha$ $\Sigma_n$-elementary in $V_\kappa$ is then defined by such
a section, and the range of that map is cofinal in $\kappa$, against
replacement.  Whether some $\kappa$ that is not inaccessible gives an
instance is not settled.

\paragraph{A universe of a structure is a Tarski model of the \zfc\ family.}
The second classical theorem is about the structures themselves, not
about derivations.  For a source formula $\varphi$, a predicate $P$ on
the elements of a structure and an environment $\eta$, \emph{Tarski
truth with carrier $P$} reads the atoms of $\varphi$ by the
structure's membership and by equality, the connectives classically,
and the quantifier as ranging over the elements that satisfy $P$
(\isn{gtg\_zv}).  With $P$ the predicate ``is a member of $u$'', this
is truth in the structure whose elements are the members of $u$.

\begin{thm}[Under the fixed-point hypothesis without infinity, a universe is a Tarski model of the \zfc\ family; classical]
\label{thm:univ-true}
In every structure that satisfies the abstract fixed-point hypothesis
without infinity (\isn{gz\_fpmodel\_core}), every element $u$ at which
the universe formula is true is, on its members, a Tarski model of the
\zfc\ family: every axiom of the family is true with carrier ``member
of $u$'', at every environment.  If the structure has a chain of
$k + 2$ universes, its top universe is such a model and, on its
members, also satisfies the chain sentence for $k+1$ universes.
\thmnames{\isn{gtg\_univ\_zfc\_true}, \isn{gtg\_chain\_top\_zfc}}{Proof: Appendix~\ref{sec:app-univ:sem}.}
\end{thm}

\noindent
On this side the statement is about the whole family at once: the
HOL theorem quantifies over every axiom of the family, which is what
``a Tarski model of the \zfc\ family'' means classically.  The caution
of one sentence per instance binds the derivations of
\cref{thm:univ-zfc,thm:univ-top} only.

The two halves of the proof are of different kinds, and the difference
matters for what the theorem rests on.  The cases of the \zf\ axioms
are direct semantic arguments from the laws of the hypothesis and the
clauses of the universe formula read by Tarski truth
(Appendix~\ref{sec:app-univ:sem} gives the route of each case).
They use no soundness fact.  The case of choice reads back the
derivation of relativized choice of \cref{thm:univ-zfc} through the
evaluation, so it uses the validity of each rule of that derivation's
packages in the evaluation, that is, soundness at the structure.  So
the theorem does assume a model of the calculus without infinity: its
hypothesis is one at
which the soundness theorem of \cref{sec:price:sound}
holds.\footnote{The hypothesis also contains a weak law for
  $\in$-induction at every body, which the proof does not use.}

The theorem is not shown to apply to any structure.  The one
structure that the development proves to satisfy the hypothesis
without infinity is the hereditarily finite model
(\cref{thm:price-hf}), and it has no element at which the universe
formula is true, even without the formula's infinity clause
(\cref{thm:univ-nonder}).

\subsection{What level 0 does not derive}
\label{sec:univ:nonder}

Without the infinity package, the set calculus derives, from no
hypotheses, none of the axioms of the levels.  The reason is the hereditarily finite model.

\begin{thm}[No universe without infinity; classical]
\label{thm:univ-nonder}
With no hypothesis:
\begin{enumerate}
\item no hereditarily finite set satisfies the universe formula, even
  without its infinity clause: in Ackermann's model of
  \cref{thm:price-hf}, $\UnvF$ is true at no element;
\item at every tag set without \PInf, level~$0$ (the set calculus
  itself) derives from no hypotheses none of these: a chain sentence
  $\Ch{k+1}$, the universe axiom $\UA$, the closed sentence
  $\sex u.\,\UnvF(u)$ that some set satisfies the universe formula
  without its infinity clause.
\end{enumerate}
\thmnames{\isn{gtg\_hf\_no\_univF}, \isn{gtg\_zero\_fin\_not\_T}, \isn{gtg\_zero\_fin\_not\_A}, \isn{gtg\_zero\_fin\_not\_exUF}}{Proof: Appendix~\ref{sec:app-univ:nonder}.}
\end{thm}

\noindent
Part~1 is the reason: a set that satisfies $\UnvF$ has a member with
no members and, by closure under pairing, with each member a member
that contains it, and in Ackermann's coding a member is a smaller
number than the set, so the set would have members above every bound.
Part~2 follows because every derivation at a tag set without \PInf\ is
true in that model.  The sentences are well formed and closed, so
their non-derivability is not an accident of syntax.  The theorem is
not an independence statement: it does not say that the negations are
not derivable.  And it says nothing at tag sets with \PInf: whether
level~$0$ derives a chain sentence there is open
(\cref{sec:univ:not}).

\subsection{A consistency sentence at each level}
\label{sec:univ:con}

\Cref{thm:adopt-con} derives, in the set calculus with set-level
totality, number induction and infinity, the consistency sentence
$\ConS$ of the node-guarded checker for \zfc.  At a level with a
universe, the same fold derives the consistency sentence of a checker
with one more axiom.

For a list $\mathit{Ps}$ of closed source sentences, the
\emph{extended table} is the table of the node-guarded checker
$\ChkS$ of \cref{sec:adopt:chk}, all 26 rows with the infinity row
among them, followed by one closed-axiom row for each sentence of
$\mathit{Ps}$, a row that recognizes exactly the code of that
sentence, under the same node guard (\isn{gtgc\_tbl}; at the empty
list it is the table of $\ChkS$, \isn{gtgc\_tbl\_Nil}).  For a closed
source sentence $\varphi$, write $\ConSx{\varphi}$ for the consistency
sentence of the checker at the table extended by $\varphi$, formed as
$\ConS$ is: no number codes a proof list accepted by that checker
whose root judgment has no hypotheses and whose conclusion is the code
of $\neg(v_0 = v_0)$.  Like $\ConS$ it is a closed $\Pi_1$ sentence of
\rga's own syntax and mentions no set.

\begin{thm}[The \zfc\ checker's consistency sentence with the level's axiom as a row; a derivation in the set calculus at the named level]
\label{thm:univ-con}
At every tag set containing \PSati\ and \PNind:
\begin{enumerate}
\item level $k+1$ derives $\ConSx{\srcCh{k+1}}$ from no hypotheses:
  the consistency sentence of the node-guarded checker for classical
  first-order \zfc\ with one more axiom row, the coded sentence that
  there is a membership chain of $k+1$ universes;
\item every level above level $k+1$, level $\lvA$ included, derives
  the same sentence $\ConSx{\srcCh{k+1}}$;
\item level $\lvA$ derives $\ConSx{\srcUA}$, with the coded universe
  axiom as the added row.
\end{enumerate}
\thmnames{\isn{gtg\_ConZFC\_T}, \isn{gtg\_ConZFC\_T\_le}, \isn{gtg\_ConZFC\_A}}{Proof: Appendix~\ref{sec:app-univ:con}.}
\end{thm}

\noindent
In plain words, the derived sentence says: for every number $p$, $p$
is not an accepted proof of $\neg(v_0 = v_0)$.  A proof here is a list
of judgments, each line licensed by a row of a fixed table: classical
first-order natural deduction with equality; the axioms of \zfc, that
is, extensionality, pairing, union, power set, infinity, foundation,
the separation and replacement schemas over membership and equality,
and choice as transversals of disjoint families; and one more axiom,
the coded sentence that there is a membership chain of $k+1$
universes, whose translation is the level's own axiom.  Every line
must be made of formula codes, and the root judgment has no
hypotheses.  The following caveats are part of the statement.
\begin{itemize}
\item \emph{It measures nothing about the strength of universes.}  The
  proof reads the added row through the level's own axiom, and the
  same argument adds a row for any closed well-formed source sentence
  whose translation a calculus with the two packages derives at every
  well-formed context, provided the calculus also derives the
  translated axiom of infinity there (\isn{gtgc\_ConE\_fin}, in the
  locale of the fold; a derived rule).  The level derives its axiom by the
  hypothesis rule, so the theorem is that generic fact at one
  sentence.
\item \emph{The comparison with level~$0$.}  At the same two
  packages, level~$0$ derives the consistency sentence $\ConSfin$ of
  the checker without the infinity row (\cref{thm:adopt-con-fin}); at
  three packages, with \PInf, it derives $\ConS$ for the full \zfc\
  table (\cref{thm:adopt-con}).  So at two packages a level with a
  universe has, beyond level~$0$, the infinity row and the added row.
  The infinity row comes from the universe formula's own infinity
  clause (\cref{sec:univ:levels}), not from anything universes
  add to infinity.
\item \emph{It is not a consistency statement about a level.}  The
  coded system is classical first-order \zfc\ plus one sentence in the
  language of membership and equality.  It is not the level: the
  checker's table has no rows for the level's own rules, among them
  set-level totality, number induction at bodies that mention sets,
  and the unfolding of the satisfaction term.  In particular the
  theorem does not say that a level proves the consistency of the
  level below it.
\item \emph{It uses set-level totality over all sets.}  The
  satisfaction term of the fold ranges over all sets, as in
  \cref{thm:adopt-con}, not over a universe; the derivation uses no
  relativization fact of \cref{sec:univ:inside} (the test theory
  \isn{GTGC\_Check} checks this by name).
\item \emph{No exactness.}  The sentence is not shown to be true in
  the omega model exactly when some coded system has no proof of a
  contradiction, as $\ConS$ is by \cref{thm:adopt-exact}.  The
  paragraph after \cref{thm:univ-con-nv} says what is mechanized
  toward that and what is not.
\end{itemize}

\begin{thm}[The extended checker accepts every proof of a contradiction of its source; classical; the acceptance a derivation in \rga]
\label{thm:univ-con-nv}
Let $\mathit{Ps}$ be a list of source sentences.  If a list of
judgments is valid for the relations of the extended table, the
node-guarded relations of the rows of $\ChkS$ and one node-guarded
closed-axiom relation per sentence of $\mathit{Ps}$, and contains the
judgment $\neg(v_0 = v_0)$ at the empty context, then \rga\ derives
that the extended checker accepts some numeral at the code of
$\neg(v_0 = v_0)$.  Consequently, at every tag set containing \PSati\
and \PNind: if such a list exists for the table extended by
$\srcCh{k+1}$, level $k+1$ derives $0 = 1$; and if one exists for the
table extended by $\srcUA$, level $\lvA$ derives $0 = 1$.
\thmnames{\isn{gtgc\_accept\_badE}, \isn{gtg\_ConZFC\_T\_nonvac}, \isn{gtg\_ConZFC\_A\_nonvac}}{}
\end{thm}

\noindent
The theorem shows that the sentences of \cref{thm:univ-con} are not
vacuous: a proof of the absurdity in the relations of the extended
table would make the level inconsistent.\footnote{The accepted number
  codes the given list with one weakening line in front, not the list
  itself.}
The theorem is the direction from lists to acceptance.  The converse
reading, from a derived acceptance back to a list valid for the
relaxed relations of the rows (those of Appendix~\ref{sec:app-sets:exact}), is mechanized as well
(\isn{gtgc\_crows\_exact}; classical).
What is not mechanized is admissibility, that such a list yields a
proof in a source calculus for \zfc\ with the added axiom, and the
completeness of the table for such a calculus: the source calculus of
\cref{sec:transl:source} has a fixed axiom set, and no source calculus
with added axioms is defined.

\begin{rem}[Why this does not conflict with G\"odel's second theorem;
  argued, with its mechanized part named]
\label{rem:univ-goedel}
At tag sets with \PSati\ and \PNind, a level with a universe derives
the consistency sentence of a checker for \zfc\ plus the level's own
axiom.  This can look like a system
proving its own consistency.  It is not, for the reason already given
for $\ConS$ in \cref{sec:adopt:exact}.  The coded theory is classical
first-order \zfc\ plus a sentence, while the level also has a
satisfaction term for the language of that theory which it proves
total, number induction at bodies that mention the term, and
separation and replacement at such bodies.  A theory
with these means proves the consistency of its base theory by the
classical argument of \cref{sec:adopt:exact}; what G\"odel's second
theorem excludes is a proof of the consistency sentence of a checker
for the level itself, with rows for those further means, and no such
checker is part of this paper (\cref{sec:gzf:props}).

That explanation is an argument.  Two mechanized facts and one
reading of a definition stand behind
it and behind the paragraph that follows: the generic fact
\isn{gtgc\_ConE\_fin} of the first caveat after \cref{thm:univ-con};
the bundle of the translation
theorem at a level (\isn{gtg\_gzfW}, at tag sets with \PSati\ and
\PInf), at which the locale form of \cref{thm:transl-embed} applies;
and, read off the definition of the extended table, that the table has
no rows for the level's own rules.

Nor can the construction be turned against the level's consistency.
To add a row for a sentence that \zfc\ refutes, the level would have
to derive that sentence's translation.  At tag sets that also have
\PInf, the level has the bundle of the translation theorem
(\isn{gtg\_gzfW}; \cref{thm:univ-wrap}), so it derives the translation
of every well-formed proof of \zfc, the refutation among them (the
locale form of \cref{thm:transl-embed}), and would already derive
$0 = 1$.  At tag sets without \PInf\ this argument says nothing.
\end{rem}

\subsection{What is not done}
\label{sec:univ:not}

The limits of this section, collected.
\begin{itemize}
\item \emph{No instance.}  No structure with a universe is constructed
  for any hypothesis of \cref{sec:univ:sem}, so every consistency
  statement above level~$0$ and \cref{thm:univ-true} are conditional
  and unwitnessed.  No relation of these hypotheses to inaccessible
  cardinals is proved; for the full model hypothesis one direction is a partly mechanized
argument (\cref{thm:univ-zermelo}).
\item \emph{A universe in place of set-level totality.}  Inside a
  universe every relativized formula is decided without set-level
  totality (\cref{thm:univ-dec}).  Whether a level without \PSati\
  derives a consistency sentence for \zfc, through a satisfaction term
  relativized to a universe, is not settled: no such satisfaction term
  and no such derivation is part of the mechanization, and
  \cref{thm:univ-con} uses set-level totality over all sets.
\item \emph{The consistency of a level at the next level.}  Not
  stated and not proved.  It would use a checker for the levels
  themselves, which the paper does not have, and
  \cref{thm:univ-top,thm:univ-con} are not substitutes for it.
\item \emph{A sentence for the whole family.}  \Cref{thm:univ-zfc}
  and \cref{thm:univ-top} are schemas.  One derived sentence saying
  that a universe satisfies every axiom of \zfc, stated through a
  satisfaction term, is not mechanized.
\item \emph{Level~$0$ with infinity.}  \Cref{thm:univ-nonder} is for
  tag sets without \PInf.  Whether the set calculus with the infinity
  package derives a chain sentence is open.
\item \emph{Levels inside the calculus.}  The levels are indexed by
  numbers of the metatheory.  A tower indexed by the calculus's own
  numerals, with one sentence quantifying over the index, is not
  defined.
\item \emph{Universes at codes.}  The levels are levels of the set
  calculus.  No universe is read at machine codes
  (\cref{sec:tcodes:limits}), and nothing here changes that.
\end{itemize}
The type calculus with universes indexed by natural numbers is read in
the levels in \cref{sec:tsets:tower}.

\section{The Type Calculi}
\label{sec:tcalc}

Beside its two kinds of package, the set packages and the strict
rule-implication, the paper has a type layer: a dependent type calculus
in Martin-L\"of's style~\cite{martin-lof80intuitionistic}, which is not
added to a system as rules but read in it.  This section
defines the calculus, its variant with one universe and its
sub-calculus without the natural numbers, and compares them with the
type theory of Smith's interpretation of Martin-L\"of's
theory~\cite{smith84interpretation}.  It closes with a term model of
the universe-free calculus, the one place in the paper where the
calculus's own terms are evaluated (\cref{sec:tcalc:tm}).  The
section's main results are the consistency of the universe-free
calculus with no hypothesis, by Smith's two-valued interpretation
(\cref{thm:tc-phi}); the comparison, in one direction, with a
transcription of Smith's rules (\cref{thm:tc-smith}); and the term
model, in which every closed element of the natural numbers evaluates
to a unique numeral (\cref{thm:tc-tm-eval,thm:tc-tm-con}).
\Cref{tab:routes} lists the paper's routes to the consistency of the
type calculi.  The next sections read the
calculi in hosts: at sets (\cref{sec:tsets}), at the codes of a
machine (\cref{sec:tcodes}), and at codes in \rga\ extended by the
strict rule-implication (\cref{sec:rimp}).

A type calculus is a package only in a weaker sense than the set
packages.  It is a
separate calculus, an inductive definition of derivable judgments,
and a host uses it only through a \emph{reading}, which sends each
derivable judgment to a derivation, or a family of derivations, of
the host; no rule of the type calculus becomes a rule of a host.  The
type layer is therefore a provability account, with the limits of the
scope paragraph of \cref{sec:intro}: a later result about the value of
a closed element of the natural numbers is about the numeral value of
the element's compiled code under a machine of the host, which is a
different object from the element.  The exception is the term model
at the end of this section, which reduces the element itself and
says nothing about its compiled code.

\subsection{Syntax and judgments}
\label{sec:tcalc:syntax}

The calculus has two syntactic sorts, types and objects, over de
Bruijn indices: variable $0$ is the innermost assumption.  The types
are the dependent product $\PiT{A}{B}$, the dependent sum
$\SigT{A}{B}$, the binary sum $A + B$, the finite types $\Fin{k}$ for
every number $k$, the identity type $\IdT{A}{a}{b}$, and the natural
numbers $\NT$.  The objects are the variables, abstraction
$\lambda_A b$ (annotated with its domain), application, pairs and the
split eliminator, the two injections and the case eliminator, the
elements $\FinEl{k}{m}$ of $\Fin{k}$ for $m < k$ and the finite
eliminator, the reflexivity proof $\refl$, zero, successor $\Sx$, and
the recursor $\recN$.  Every eliminator carries its motive, a type with
one extra free variable.  Pairs, the injections and $\refl$ carry no annotation, so an object
can be derived at several types (the left injection of
$\FinEl{1}{0}$ at $\Fin{1} + \Fin{0}$ and at $\Fin{1} + \Fin{1}$), and
no uniqueness of typing is claimed.

A \emph{context} $\Gamma$ is a list of types, innermost first.  There
are five judgment forms:
\[
  \Jty{\Gamma}{A}, \qquad \Jteq{\Gamma}{A}{B}, \qquad \Jel{\Gamma}{a}{A},
  \qquad \Jeleq{\Gamma}{a}{b}{A}, \qquad \Jmor{\Delta}{\sigma}{\Gamma}.
\]
The first four are the usual ones.  The fifth says that the
substitution $\sigma$, a map from variables to objects, is a
\emph{context morphism} from $\Delta$ to $\Gamma$: it sends each
variable of $\Gamma$ to an object of the substituted entry type over
$\Delta$.  Weakening and substitution are not separate rule families.
They are one primitive rule family, substitution along a context
morphism, together with five generators for morphisms (the empty
morphism, the identity, weakening by one entry, extension by one
element, and composition); weakening and substitution at every depth
are derived instances.  Two further rules state
\emph{functionality along equal morphisms}: replacing any number of
leading components of a morphism by judgmentally equal objects yields
equal types and equal objects.  Substitution of equal elements at the
last variable is the one-component instance.

There is no context-formation judgment.  Rules with no premise about
their context hold at every list of types.  For example, the
formation rule of $\NT$ concludes $\Jty{\Gamma}{\NT}$ for every
$\Gamma$, including lists whose entries are not types.  None of this
affects the consistency results of the next sections, whose
statements are about the empty context, but it does affect every
statement about open judgments.  A context is \emph{valid} when each
entry is a derivable type over the entries below it; the empty
context is valid.  Every result below that reads an open judgment has
context validity as a hypothesis, stated in the theorem.

\subsection{The rules}
\label{sec:tcalc:rules}

The calculus $\Mc$ (Isabelle: \isn{gml\_der}) has 65 rules, generated
from one rule table:
\begin{itemize}
\item 22 general rules: the variable rule, reflexivity, symmetry and
  transitivity for both equality judgments, conversion of an element
  and of an element equality along a type equality, the five morphism
  generators, the four substitution rules along a morphism, the two
  rules for substitution of equal elements at the last variable, and
  the two rules of functionality along equal morphisms;
\item 8 rules for $\Pi$ (formation and its congruence, introduction
  and the $\xi$ rule, application and its congruence, $\beta$ and
  $\eta$), 7 for $\Sigma$, 10 for $+$;
\item 5 for identity: formation and its congruence, introduction of
  $\refl : \IdT{A}{a}{a}$, \emph{reflection}, which concludes
  $\Jeleq{\Gamma}{a}{b}{A}$ from an element of $\IdT{A}{a}{b}$, and
  \emph{uniqueness of identity proofs}, which concludes that every
  element of $\IdT{A}{a}{b}$ equals $\refl$;
\item 5 for the finite types, one family schematic in $k$;
\item 8 for the natural numbers: formation, zero, successor and its
  congruence, the recursor at a dependent motive, its congruence, and
  the two computation equations.
\end{itemize}
Identity is therefore extensional: there is no eliminator $J$ among
the rules, and judgmental equality and identity coincide.  The
premises that a semantic reading uses (for instance, that the domain
of a $\lambda$-abstraction is a type) are explicit premises of the
rules.  \Cref{fig:tc-rules} displays the key rules.

\begin{figure}[tp]
\centering\small
\[
\begin{gathered}
\tcR{\Jty{\Gamma}{A} \quad \Jty{A,\Gamma}{B}}{\Jty{\Gamma}{\PiT{A}{B}}}{piF}
\qquad
\tcR{\Jty{\Gamma}{A} \quad \Jel{A,\Gamma}{b}{B}}{\Jel{\Gamma}{\lambda_A b}{\PiT{A}{B}}}{lamI}
\\[1.2ex]
\tcR{\Jty{A,\Gamma}{B} \quad \Jel{\Gamma}{f}{\PiT{A}{B}} \quad \Jel{\Gamma}{a}{A}}{\Jel{\Gamma}{f\,a}{B[a]}}{appE}
\\[1.2ex]
\tcR{\Jty{A,\Gamma}{B} \quad \Jel{A,\Gamma}{b}{B} \quad \Jel{\Gamma}{a}{A}}{\Jeleq{\Gamma}{(\lambda_A b)\,a}{b[a]}{B[a]}}{beta}
\qquad
\tcR{\Jty{\Gamma}{A} \quad \Jty{A,\Gamma}{B} \quad \Jel{\Gamma}{f}{\PiT{A}{B}}}{\Jeleq{\Gamma}{\lambda_A (f^{\uparrow}\,v_0)}{f}{\PiT{A}{B}}}{eta}
\\[1.2ex]
\tcR{\Jty{\Gamma}{A} \quad \Jel{\Gamma}{a}{A} \quad \Jel{\Gamma}{b}{A}}{\Jty{\Gamma}{\IdT{A}{a}{b}}}{idF}
\qquad
\tcR{\Jel{\Gamma}{a}{A}}{\Jel{\Gamma}{\refl}{\IdT{A}{a}{a}}}{reflI}
\\[1.2ex]
\tcR{\Jel{\Gamma}{c}{\IdT{A}{a}{b}} \quad \Jel{\Gamma}{a}{A} \quad \Jel{\Gamma}{b}{A}}{\Jeleq{\Gamma}{a}{b}{A}}{idE}
\qquad
\tcR{\Jel{\Gamma}{c}{\IdT{A}{a}{b}} \quad \Jel{\Gamma}{a}{A} \quad \Jel{\Gamma}{b}{A}}{\Jeleq{\Gamma}{c}{\refl}{\IdT{A}{a}{b}}}{idUIP}
\\[1.2ex]
\tcR{\Jty{\NT,\Gamma}{C} \quad \Jel{\Gamma}{z}{C[0]} \quad \Jel{C,\NT,\Gamma}{s}{C^{+}} \quad \Jel{\Gamma}{n}{\NT}}{\Jel{\Gamma}{\recN(C,z,s,n)}{C[n]}}{recE}
\\[1.2ex]
\tcR{\Jty{\NT,\Gamma}{C} \quad \Jel{\Gamma}{z}{C[0]} \quad \Jel{C,\NT,\Gamma}{s}{C^{+}}}{\Jeleq{\Gamma}{\recN(C,z,s,0)}{z}{C[0]}}{recBeta0}
\\[1.2ex]
\tcR{\Jty{\NT,\Gamma}{C} \quad \Jel{\Gamma}{z}{C[0]} \quad \Jel{C,\NT,\Gamma}{s}{C^{+}} \quad \Jel{\Gamma}{n}{\NT}}{\Jeleq{\Gamma}{\recN(C,z,s,\Sx\,n)}{s[n, \recN(C,z,s,n)]}{C[\Sx\,n]}}{recBetaS}
\\[1.2ex]
\tcR{}{\Jmor{\Delta}{\sigma}{[\,]}}{morEmp}
\quad
\tcR{}{\Jmor{\Gamma}{\mathrm{id}}{\Gamma}}{morId}
\quad
\tcR{\Jty{\Delta}{B}}{\Jmor{B,\Delta}{\mathrm{wk}}{\Delta}}{morWk}
\quad
\tcR{\Jmor{\Delta}{\sigma}{\Gamma} \quad \Jel{\Delta}{a}{A[\sigma]}}{\Jmor{\Delta}{(a,\sigma)}{A,\Gamma}}{morExt}
\\[1.2ex]
\tcR{\Jmor{\Delta}{\sigma}{\Gamma} \quad \Jmor{\Theta}{\rho}{\Delta}}{\Jmor{\Theta}{\rho\circ\sigma}{\Gamma}}{morComp}
\qquad
\tcR{\Jty{\Gamma}{A} \quad \Jmor{\Delta}{\sigma}{\Gamma}}{\Jty{\Delta}{A[\sigma]}}{subTy}
\\[1.2ex]
\tcR{\Jty{\Gamma}{B} \quad \Jmor{\Delta}{\sigma_{\ge k}}{\Gamma_{\ge k}} \quad \text{(E)}}{\Jteq{\Delta}{B[\sigma]}{B[\sigma']}}{eqMorTy}
\end{gathered}
\]
\caption{Key rules of $\Mc$, transcribed from the generated rule table
(Isabelle: \isn{gml\_der}; rule names after \isn{gml\_d\_}).  Contexts
are written innermost first, and variables are de Bruijn indices:
$A,\Gamma$ extends $\Gamma$ by $A$ as variable~$0$; $B[a]$ substitutes
$a$ for variable~$0$; $f^{\uparrow}$ lifts $f$ past one binder; in the
recursor, $C^{+}$ is $C$ at $\Sx\,v_1$ over the two new variables, and
$s[n, r]$ substitutes $n$ and $r$ for the two variables of the step;
$\rho\circ\sigma$ applies $\rho$ to each component of $\sigma$.  In
the functionality rule, $\sigma_{\ge k}$ and $\Gamma_{\ge k}$ drop the
first $k$ components and entries, $k$ is at most the length of
$\Gamma$, and (E) says: $\sigma$ and $\sigma'$ agree from component $k$
on, each of the first $k$ components of $\sigma$ equals that of
$\sigma'$ as elements of the entry type substituted by the later
components of $\sigma$, and the first $k-1$ of those entries are
types over the later ones.  Not shown: the
congruence rules, $\xi$, the general rules, and the rules of $\Sigma$,
$+$ and the finite types.  In the guarded calculus $\Mg{g}$ of
\cref{sec:tcodes} the rules piF, lamI, $\xi$, beta and eta carry the
extra premise $g(A)$, and the congruence of piF the premises $g(A)$ and
$g(A')$ (Isabelle: \isn{gml\_derGF}); every other rule is unchanged.
The universe rules of $\Mu$ are summarized in the text.  Derived, not
primitive: weakening at each judgment form (\isn{gml\_der\_wkTy},
\isn{gml\_der\_wkEl}) and substitution at the last variable
(\isn{gml\_der\_instTy}, \isn{gml\_der\_instEl}).  Primitive but
redundant: substitution of equal elements at the last variable,
derivable as functionality along equal morphisms
(\cref{thm:tc-eqsub}).}
\label{fig:tc-rules}
\end{figure}

The eight rules of the natural numbers carry a flag in the inductive
definition, and the calculus without them, $\Mfin$ (Isabelle:
\isn{gml\_der\_fin}), has the remaining 57 rules.  Its types are built
from the finite types by $\Pi$, $\Sigma$, $+$ and identity.

The calculus $\Mu$ (Isabelle: \isn{gml\_uder}) adds one universe in
Tarski's style, by 19 rules, to the 65: the formation rule of
$\UT$; the decoding $\TdT{a}$, a type for each $a : \UT$, with its
congruence; for each of $\Pi$, $\Sigma$, $+$ and identity, a code in
$\UT$, the congruence of the code and the decoding equation, which
says, for instance, that $\TdT{\dot\Pi(a, b)}$ equals
$\PiT{\TdT{a}}{\TdT{b}}$ judgmentally; and for the finite types and
for $\NT$, a code and its decoding equation, with no congruence
rule.  There is one universe, no hierarchy and no
universe elimination; $\Mu$ has 84 rules.  The variant $\Mufin$
without the natural numbers drops the eight rules of $\NT$ and the two
of its code.

Three choices of the design matter for what follows.  Identity is
extensional, with reflection and uniqueness of identity proofs.
Nothing is claimed about the decidability of judgmental equality or of
type checking.  Substitutions are HOL functions on all variable
indices, so morphism judgments are not finite objects, and nothing is
claimed about the enumerability of the calculus
(\cref{sec:rimp:limits}).  And $\Mu$, with its variant $\Mufin$, is
defined over its own syntax, with the 65 rules of $\Mc$ restated: the
inclusion of $\Mc$ in $\Mu$ is not mechanized (argued: every rule of $\Mc$ is restated in $\Mu$).

\begin{thm}[Equal elements give equal instances of a type family; classical]
\label{thm:tc-eqsub}
In each of the two calculi with and without the natural numbers, if
$\Jeleq{\Gamma}{a}{a'}{A}$ and $\Jty{A,\Gamma}{B}$ are derivable, then
so is $\Jteq{\Gamma}{B[a]}{B[a']}$.
\thmnames{\isn{gml\_der\_eqSubTy}}{Proof: Appendix~\ref{sec:app-types:pres}.}
\end{thm}

\noindent
So the primitive rule for substitution of equal elements at the last
variable is redundant: it is the one-component instance of
functionality along equal morphisms.  The same holds for elements.

\begin{thm}[Presupposition; classical]
\label{thm:tc-pres}
Every derivable judgment has derivable presuppositions for the element
and equality forms: the type of a derivable element judgment is a
derivable type, both sides of a derivable type equation are derivable
types, and both sides of a derivable element equation are derivable
elements of its type, which is a derivable type.  Nothing is asserted
of type judgments and of morphism judgments.
\thmnames{\isn{gml\_der\_pres}}{Proof: Appendix~\ref{sec:app-types:pres} (\cref{lem:app-types:pres}).}
\end{thm}

\noindent
The theorem holds unconditionally,
for both values of the flag, and has a twin for $\Mu$
(\isn{gml\_uder\_pres}).  Small sanity derivations are mechanized as
well: a closed equation stating that an instance of the recursor at
the argument $1$ equals $1$ at $\NT$ (\isn{gml\_ex\_rec}), an $\eta$
instance (\isn{gml\_ex\_eta}), and a large elimination into the
universe, a type over $\NT$ defined by the recursor at the motive
$\UT$ and decoded (\isn{gml\_uex\_large}).
The universe is used in one more derivation, which the next theorem
records.

\begin{thm}[Peano's fourth axiom with a universe; classical]
\label{thm:tc-peano4}
The calculus $\Mu$ derives a closed element of
\[
  \PiT{n : \NT}{\bigl(\IdT{\NT}{0}{\Sx\,n} \to \Fin{0}\bigr)}.
\]
\thmnames{\isn{gml\_uex\_peano4}}{}
\end{thm}

\noindent
The element is $\lambda n.\,\lambda p.\,\FinEl{1}{0}$, typed through
a conversion: under the hypothesis $p$, reflection gives $0 = \Sx\,n$,
and a type defined by recursion on $\NT$ into the universe turns that
equation into the type equation $\Fin{1} = \Fin{0}$.
Without the universe the same type has no closed element.  That is
Smith's independence result~\cite{smith88independence} for type theory
without universes, and it is mechanized here for $\Mc$.  Smith reads
every type as a truth value, after the consistency proof of Hilbert
and Ackermann, and states that his argument works for any of the
different formulations of Martin-L\"of's type
theory~\cite[p.~840]{smith88independence}.

\begin{thm}[Smith's two-valued interpretation; classical]
\label{thm:tc-phi}
With no hypothesis:
\begin{enumerate}
\item For every type $A$ and objects $a, b$, neither $\Mc$ nor $\Mfin$
  derives a closed element of $\IdT{A}{a}{b} \to \Fin{0}$.
\item $\Mc$ derives no closed element of
  $\PiT{n : \NT}{\bigl(\IdT{\NT}{0}{\Sx\,n} \to \Fin{0}\bigr)}$:
  Peano's fourth axiom is not derivable.
\item Neither $\Mc$ nor $\Mfin$ derives a closed element of $\Fin{0}$.
\end{enumerate}
\thmnames{\isn{gml\_phi\_no\_neg\_id}, \isn{gml\_phi\_peano4}; also \isn{gml\_phi\_consistent}}{Proof: Appendix~\ref{sec:app-types:phi}.}
\end{thm}

\noindent
So Peano's fourth axiom is derivable with one universe
(\cref{thm:tc-peano4}) and not without it (part~2), each statement
about the calculi of this paper.\footnote{The two calculi have
different syntax, and no embedding theorem relates them: the pair
compares two derivability facts, not the two calculi through a map.}
Part~1 holds even at $A = \Fin{2}$
with its two distinct elements: the calculus does not refute an
identity between two closed elements.  The interpretation sends a type
to a truth value and ignores objects: products to implication,
$\Sigma$ to conjunction, $+$ to disjunction, $\Fin{k}$ to $0 < k$,
$\NT$ and every identity type to true.  Reading an identity type as
true is what Smith notes for the identity rules of Martin-L\"of's 1982
paper (his reference~[4])~\cite[pp.~841--842]{smith88independence},
which, like those of $\Mc$, are extensional in this paper's terms.\footnote{For
the earlier formulation of the identity rules that he uses, the one
that keeps judgmental equality decidable (intensional, in this paper's terms),
Smith reads an identity type as the value of its underlying type.}
The proof is an instance of the calculus's rule locale
(\isn{gml\_rules}; \cref{sec:tsets:gen}), whose one rule induction
(\isn{gml\_sound}) does the work; the generic semantic layer is not
used.  Smith's
argument is finitary~\cite[section~3.3]{smith88independence}; the
mechanized proof is a HOL theorem and is not claimed to be finitary.

\begin{table}[tp]
\centering
\footnotesize
\begin{tabular}{@{}r@{\ \ }p{0.19\linewidth}p{0.12\linewidth}p{0.09\linewidth}p{0.33\linewidth}p{0.13\linewidth}@{}}
\toprule
 & route & calculus & statement & hypothesis, or none (with the HOL theorem used) & theorem \\
\midrule
1 & two-valued interpretation & $\Mc$, $\Mfin$ & E, P & none; no host & \cref{thm:tc-phi} \\
2 & two-valued interpretation of the transcriptions of Smith's rules &
  $\TTln$, $\TTsn$, $\TTan$; $\Mc$ & E, P; E &
  none; for $\Mc$ through the comparison of \cref{thm:tc-smith} &
  \cref{thm:tc-phi-smith} \\
3 & term model & $\Mc$, $\Mfin$; $\TTsn$, $\TTan$ & E, Z; Z &
  none; no host & \cref{thm:tc-tm-con,thm:tc-tm-smith} \\
\midrule
4 & reading at sets & $\Mc$ & E, Z &
  the abstract fixed-point hypothesis, or the tier~2 class hypothesis;
  or, with no model hypothesis, the premise that \gminus\ derives no
  $0 = 1$ &
  \cref{thm:ts-con,thm:ts-con-cm,thm:ts-con-rel} \\
5 & reading at sets, without infinity & $\Mfin$ & E &
  none (HOL theorem: the set calculus without infinity is consistent,
  \cref{thm:price-fin}) & \cref{thm:ts-fin} \\
6 & reading at sets, one universe & $\Mu$ & E, Z &
  the abstract fixed-point hypothesis at a structure with an element
  that satisfies the universe formula & \cref{thm:ts-univ} \\
7 & reading at sets, indexed universes & $\Mun{n}$, $\Mun{\omega}$ & E, Z &
  the level-$n$ model hypothesis; for $\Mun{\omega}$ an omega-sequence
  of universes or the universe-axiom hypothesis &
  \cref{thm:ts-tower-con} \\
\midrule
8 & reading at codes in \rga & $\Mpos$ & E, Z &
  none (HOL theorem: \rga\ is consistent) & \cref{thm:tk-con} \\
9 & reading at codes in a host with \ati & $\Mc$ & E, Z &
  an omega-sound host with \ati; at \oga\ none (HOL theorem: \oga\ is
  omega-sound) & \cref{thm:tk-conT} \\
10 & reading at codes in $\rgaRIM$ & $\Mc$ & E, Z &
  none (HOL theorem: the host is sound for its extended certificate
  evaluation, \cref{thm:grk-tab}) & \cref{thm:grk-con} \\
\bottomrule
\end{tabular}
\caption{Routes to the consistency of the type calculi.  E: the
  calculus derives no closed element of the empty type $\Fin{0}$.  Z:
  it does not derive $0 = \Sx\,0 : \NT$ in the empty context.  P: it
  derives no closed element of a negated identity type and, where the
  calculus has $\NT$, none of Peano's fourth axiom.  Where a row lists
  calculi in two groups separated by a semicolon, the statements are
  grouped the same way.  Every row is a classical theorem.  No instance of
  the model hypotheses of rows 4, 6 and~7 is constructed in HOL
  (\cref{sec:price:inst}); rows 6 and~7 have forms for the
  calculi without the natural numbers, stated with the theorems, of
  which \cref{thm:ts-tower-zero} has no hypothesis.  Rows 4 to~10 are
  proved in \cref{sec:tsets,sec:tcodes,sec:rimp}; the table is placed
  here as a map.}
\label{tab:routes}
\end{table}

The paper proves the fact of part~3 by other routes as well, and
\cref{tab:routes} lists every route to the consistency of a type
calculus in this paper, each with its hypothesis or, where it has
none, the HOL theorem that it uses.  The interpretation gives nothing
about the equation $0 = \Sx\,0 : \NT$.  It reads every element
equation as true, so it validates making all elements of a type
equal.  Smith observes the propositional form of this, a new constant
to which every element of a type is equal~\cite[section~3.1]{smith88independence},
and that consistency in the sense that no closed element of
$\IdT{\NT}{0}{\Sx\,0}$ is derivable is not covered by his
theorem~\cite[section~3.3]{smith88independence}.  The
non-derivability of $0 = \Sx\,0 : \NT$ comes from the routes marked Z
in \cref{tab:routes}.  Nor does the interpretation
extend to $\Mu$ (argued, not mechanized): it would have to give the
decoding $\TdT{a}$ a value without reading the object $a$, while the
decoding equations make the decodings of the codes of $\Fin{0}$ and
$\Fin{1}$ false and true, as Smith notes for
universes~\cite[section~3.4]{smith88independence}.

\subsection{The comparison with Smith's theory}
\label{sec:tcalc:smith}

Smith's interpretation~\cite{smith84interpretation} reads a type
theory, which he calls TT~\cite{martin-lof82constructive}, in a type-free theory of propositions.
The type forms of TT are exactly those of $\Mu$: $\Pi$, $\Sigma$, $+$,
the identity type, the finite types, $\NT$, one universe $\UT$ and its
decoding $\TdT{a}$.  TT has $J$ where $\Mc$ has uniqueness of identity
proofs, and its objects are type-free: $\lambda$-abstractions and
eliminators carry no annotations.  Its judgments are made under
assumptions in natural-deduction style, with discharge.  These three
differences fix the shape of the comparison.  It is made with a
transcription of Smith's rules, not with Smith's theory, and in one
direction only.

\paragraph{The transcription.}  The \emph{explicit} transcription $\TTs$
(Isabelle: \isn{gms\_sder}) renders the rules printed on pages
731--736 of Smith's paper as an inductive definition over list
contexts.  It was read from the page images, and its decisions are
listed in Appendix~\ref{sec:app-smith}; the main ones are these.  Assumptions
become list contexts, and context validity becomes a judgment of its
own, with two rules that Smith does not print.  Smith's convention
that the type of an element conclusion is derivable becomes an
explicit premise.  Rules with no printed premise get the premise that
their context is valid.  The explicit variant makes explicit a premise
that Smith presupposes and does not print: it adds, to the
eliminations of $\Sigma$, $+$, identity and the finite types, the
premise that the motive is a type over its variable.  The
\emph{literal} variant $\TTl$ follows Smith's printed text and omits
that premise.  The explicit calculus derives only what the literal
one derives (\isn{gms\_sderF\_lax}); whether the literal one derives
more is not known.  The Isabelle names call the explicit variant
\emph{strict} and the literal one \emph{lax}.  One printed rule, the
congruence of pairs, is misprinted as a repeat of the congruence of
$\Sigma$-formation; it is replaced by the pair congruence of
Martin-L\"of's 1984 rules~\cite{martin-lof84constructive}, the one
printed rule that the transcription replaces.
The universe-free calculus $\TTsn$ is the
transcription without its 22 universe rules, a restriction made here.
Weakening is not a rule of the transcription; it is admissible in the
explicit transcription (\isn{gms\_swk\_ren}; classical), and exchange
of independent assumptions is neither a rule nor shown admissible.
In the explicit transcription, uniqueness of identity proofs is
derivable from $J$ and reflection (\isn{gms\_sd\_uip}; classical).

The \emph{erasure} $\er{\cdot}$ drops the annotations of $\Mc$ and
$\Mu$: the domain of a $\lambda$ and the motives of the eliminators;
de Bruijn indices stay.  A morphism
judgment has no counterpart in Smith's rules; it erases to the element
judgments of its components, each at the erased entry type substituted
by the later components.

\begin{thm}[Into the explicit transcription; classical]
\label{thm:tc-smith}
Let $\mathcal{J}$ be derivable in $\Mc$ over a valid context.  Then the erased
context is valid in $\TTsn$ and the erased judgment $\er{\mathcal{J}}$ is
derivable in $\TTsn$.  The same holds for $\Mu$ and $\TTs$, with the
universe rules.
\thmnames{\isn{gms\_gml\_smith}, \isn{gms\_gmu\_smith}}{Proof: Appendix~\ref{sec:app-types:smith}.}
\end{thm}

\noindent
Over valid contexts, then, each judgment of the two calculi erases to
a derivable judgment of the explicit transcription of Smith's printed
rules, and hence of the literal one.  The proof does not translate
derivations rule by rule.  It reads the calculi in the explicit
transcription through a semantic layer of its own, a syntactic reading
by pairs of target substitutions over an abstract target calculus,
which shares with the reading at sets only the rule locales and their
rule induction (\cref{sec:tsets:gen}).  It then takes the reading at
the identity pair of substitutions over the erased valid context
(Appendix~\ref{sec:app-types:smith}).

\paragraph{The Church-style variant.}  The converse direction would
need an elaboration of Smith's type-free objects into annotated ones,
and none is mechanized.  What is mechanized is a comparison on the
annotated syntax of $\Mc$ and $\Mu$.  The calculus $\TTa$ (Isabelle: \isn{gmsa\_der}) is a
Church-style variant of the explicit transcription, generated from the
same rule table: $\lambda$ carries its domain, each eliminator carries
its motive, every elimination has the premise that its motive is a
type, and the congruence rules of annotated forms allow the
annotations to differ by a judgmental equality.  $\TTa$ is not a
calculus that Smith prints: his objects are type-free.  Its
universe-free restriction is $\TTan$.  A near-identity map sends the
syntax of $\Mc$ (resp.\ $\Mu$) to that of $\TTa$, keeping the
annotations.

\begin{thm}[Ours and the Church-style variant; classical]
\label{thm:tc-smitha}
Let $\mathcal{J}$ be a judgment of $\Mc$ other than a morphism judgment.  Then
$\mathcal{J}$ is derivable in $\Mc$ over a valid context exactly when $\TTan$
derives the validity of the mapped context and the mapped judgment.
The same holds for $\Mu$ and $\TTa$.
\thmnames{\isn{gmsa\_gml\_iff}, \isn{gmsa\_gmu\_iff}}{Proof: Appendix~\ref{sec:app-types:smith}.}
\end{thm}

\noindent
The direction
from $\TTa$ into $\Mc$ and $\Mu$ reads $J(c, d)$ as $d$, which is how
uniqueness of identity proofs makes $J$ definable
(\isn{gmsa\_gu\_der}, \isn{gmsa\_gl\_der}).  Composing the forward
direction with the erasure of $\TTa$ (\isn{gmsa\_er\_sder})
re-derives \cref{thm:tc-smith} for the four judgment forms other than
morphisms, by a second route (\isn{gmsa\_gml\_smith\_er}).  In $\TTa$
the $J$-free form of every derivable judgment is derivable, and on
$J$-free judgments $\TTa$ agrees with $\Mc$ and $\Mu$ (\isn{gmsa\_drop\_der}, \isn{gmsa\_Jfree\_iff}; the form without
the universe has an explicit hypothesis that the judgment mentions no
universe).

\paragraph{The transcription without universe rules is consistent.}
The two-valued interpretation of \cref{thm:tc-phi} also reads the
transcription.  There is no rule locale for the transcription, so the
literal calculus gets one direct rule induction (\isn{gms\_phi\_sound});
the explicit calculus follows by the inclusion \isn{gms\_sderF\_lax},
and $\TTan$ by its erasure into the explicit one (\isn{gmsa\_er\_sder}).
Write $\TTln$ for the literal transcription without its universe
rules.

\begin{thm}[The two-valued interpretation of the transcriptions; classical]
\label{thm:tc-phi-smith}
None of the three transcriptions without universe rules, the literal
$\TTln$, the explicit $\TTsn$ and the Church-style $\TTan$, derives a
closed element of $\Fin{0}$, of a
negated identity type, or of Peano's fourth axiom
$\PiT{n : \NT}{\bigl(\IdT{\NT}{0}{\Sx\,n} \to \Fin{0}\bigr)}$.
\thmnames{\isn{gms\_phi\_consistent\_lax}, \isn{gms\_phi\_peano4\_lax}; also \isn{gms\_phi\_consistent\_strict}, \isn{gmsa\_phi\_consistent}, \isn{gms\_phi\_no\_neg\_id\_lax}, \isn{gms\_phi\_no\_neg\_id\_strict}, \isn{gmsa\_phi\_no\_neg\_id}, \isn{gms\_phi\_peano4\_strict}, \isn{gmsa\_phi\_peano4}}{Proof: Appendix~\ref{sec:app-types:phi}.}
\end{thm}

\noindent
The transcription without universe rules is therefore consistent in
the sense of the empty type.  With \cref{thm:tc-smith} this gives
another route to part~3 of \cref{thm:tc-phi} (row~2 of
\cref{tab:routes}): by the corollary
\isn{gms\_gml\_N0\_lax} of the theorem's first half, $\Mc$ derives no
closed element of $\Fin{0}$ if $\TTln$ derives none; $\TTln$ derives
none (\isn{gms\_phi\_consistent\_lax}), so neither does $\Mc$
(\isn{gms\_phi\_gml\_N0}).  For the second half, about $\Mu$ and
$\TTs$ with the universe rules, the corresponding antecedent, the
consistency of the transcription with its universe rules, is not
proved.  The
two-valued interpretation says nothing about the equation $0 = \Sx\,0
: \NT$ in the transcription; for the explicit and Church-style
transcriptions without universe rules, the term model of
\cref{sec:tcalc:tm} shows that it is not derivable
(\cref{thm:tc-tm-smith}).

\paragraph{Summary.}  The calculi of this paper are
Martin-L\"of-style calculi whose rule tables follow Smith's rule by
rule, after erasure (a reading of the two tables, not a theorem), with
the differences listed in Appendix~\ref{sec:app-smith}.  They are related to
the transcription of his rules by the one direction of
\cref{thm:tc-smith}, and to the Church-style variant $\TTa$ by the equivalences of
\cref{thm:tc-smitha}.  Nothing is proved about Smith's theory itself:
about natural deduction with discharge, about his type-free theory of
propositions, or about his 1984 interpretation in it.

\subsection{A term model}
\label{sec:tcalc:tm}

Of the routes of \cref{tab:routes}, the two-valued interpretation
has no hypothesis, but it reads every element equation as true and so
says nothing about $0 = \Sx\,0 : \NT$; the readings of the next
sections refute that equation in a host.  This subsection gives a
third kind of argument, which uses neither a host nor a hypothesis: a
term model of the universe-free calculus, built in HOL from the
calculus's own terms (classical).  The construction is the standard one.
Types are read by recursion on their structure as relations on terms
under a reduction, in the computability style of
Tait~\cite{tait67intensional} that Martin-L\"of used for his theory of
types~\cite{martin-lof72intuitionistic}, and as partial equivalence
relations with a semantic type equality, in the style of Allen's
definition of Martin-L\"of's types~\cite{allen87nontype} and Harper's
type systems over an operational semantics~\cite{harper92constructing}.
Logical-relations proofs for dependent type theory, such as Coquand's
proof of canonicity and normalization~\cite{coquand19canonicity} and Abel, \"Ohman and Vezzosi's
proof of decidability of conversion~\cite{abel18decidability}, refine the same method.
What is new is not the method but its result for the calculi of this
paper: the paper's only evaluation statements about the calculus's own
terms rather than their compiled codes, and the non-derivability of
$0 = \Sx\,0 : \NT$ in the explicit transcription of Smith's rules.

\paragraph{The model.}  The model lives on the syntax without
annotations, the target of the erasure $\er{\cdot}$ of
\cref{sec:tcalc:smith}, which is also the syntax of the
transcriptions.
\begin{itemize}
\item \emph{Reduction.}  A \emph{weak-head step} applies a
  computation rule of an eliminator at its principal argument: a
  $\lambda$ applied to an argument, the split of a pair, the case
  eliminator at an injection, the finite eliminator at an element, the
  recursor at $0$ and at a successor, and Smith's $J$ at $\refl$; and
  it steps inside the principal argument of an eliminator, and nowhere
  else.  These are the calculus's computation rules together with the
  transcription's $J$ rule, except that the
  finite eliminator's rule does not compare the index $k$ of the
  eliminator with that of the element, so the step is slightly more
  liberal than the calculus at that one rule.  The step is
  deterministic (\isn{gtm\_st\_det}).
\item \emph{Evaluation.}  A term \emph{evaluates to the numeral} $k$
  when it reduces in finitely many steps to $0$ and $k = 0$, or to
  $\Sx\,u$ with $u$ evaluating to $k - 1$.  Since reduction does not
  enter a successor, evaluation is hereditary: it is repeated under
  each successor it exposes.  By determinism a term evaluates to at
  most one numeral (\isn{gtm\_nv\_unique}).
\item \emph{Relations.}  For each type $A$ and each \emph{environment}
  $\rho$, an assignment of terms to variables, a relation on terms
  (\isn{gtm\_EL}): at $\PiT{A}{B}$, related arguments go to related
  applications; at $\SigT{A}{B}$, both terms reduce to pairs with
  related components; at $A + B$, both reduce to the same injection of
  related terms; at $\IdT{A}{a}{b}$, the endpoints are related at $A$
  and both terms reduce to $\refl$; at $\Fin{k}$, both reduce to one
  element $m_k$ with $m < k$; at $\NT$, both evaluate to one numeral.
  A semantic type equality (\isn{gtm\_TyR}) relates a type under one
  environment to a type under another.  The universe and its decoding
  have the empty relation and are no semantic types: the model is of
  the universe-free calculus.
\item \emph{Closure.}  Types related by the semantic type equality
  have equal relations; the type equality is symmetric and transitive;
  and the relation of each type is a partial equivalence, closed under
  head expansion: if $x$ is related to $y$ and $d$
  reduces to $x$, then $d$ is related to $y$ (\isn{gtm\_per}, by
  induction on the type).
\item \emph{Judgments.}  A context is \emph{semantically valid} when
  each entry is a semantic type over the entries below it
  (\isn{gtm\_KC}), and a judgment over a context holds when the context
  is semantically valid and, for every pair of environments related
  entrywise, the judgment's relation holds of the two closings; for
  an element judgment, the closings of the element by the two
  environments are related at the type.  Validity is part of every
  judgment because the case of the recursor uses it
  (Appendix~\ref{sec:app-types:tm}).
\end{itemize}
The model is a new target of the interface through which
\cref{thm:tc-smith} reads the calculi in the explicit transcription:
every assumption of the abstract target and of the six locales of the
type formers holds at the model's judgments (\isn{gtm\_tgt},
\isn{gtm\_L\_all}), so the rule induction already mechanized for that
comparison reads every judgment derivable in $\Mc$ or $\Mfin$ into
the model.  A closed element judgment then gives the relation at the
identity environment.  Finally, the step has a counterpart on the
annotated terms of the calculus (\isn{gtm\_gst}), which carries the
annotations and motives along unchanged, and evaluation of an
annotated term coincides with evaluation of its erasure
(\isn{gtm\_gnv\_iff}), by a forward and a backward simulation over the
erasure.  The definitions of the step on annotated terms and
of evaluation, as generated, are in Appendix~\ref{sec:app-stmts}.

\begin{thm}[Evaluation in the term model; classical]
\label{thm:tc-tm-eval}
At both values of the flag, so for $\Mc$ and for $\Mfin$, with no hypothesis:
\begin{enumerate}
\item every closed element of $\NT$ evaluates, under weak-head
  reduction on the calculus's own terms, to a unique numeral; with reduction also
  allowed under a successor, it reduces to that numeral itself,
  $\Sx^k\,0$;
\item judgmentally equal closed elements of $\NT$ evaluate to the
  same numeral;
\item if the equation of the numerals $\Sx^j\,0$ and $\Sx^k\,0$ at $\NT$
  is derivable in the empty context, then $j = k$.
\end{enumerate}
\isastmt{gtm-eval-unique}
\isastmt{gtm-eval-eq}
\isalegend{\isn{gml\_derF}~$n$ is the calculus at the flag $n$ ($\Mc$ when $n$ is true, $\Mfin$ when it is false); \isn{JEl}~[]~$a$~\isn{gmlNat} is the judgment $a : \NT$ in the empty context, and \isn{JElEq}~[]~$a$~$b$~\isn{gmlNat} the equation $a = b : \NT$ there; \isn{gtm\_gnv}~$a$~$k$ says that $a$ evaluates to the numeral of $k$.}
\thmnames{\isn{gtm\_eval\_unique}, \isn{gtm\_eval\_eq}; also \isn{gtm\_eval}, \isn{gtm\_eval\_red}, \isn{gtm\_num\_inj}}{Proof: Appendix~\ref{sec:app-types:tm}.}
\end{thm}

\begin{thm}[Consistency by the term model; classical]
\label{thm:tc-tm-con}
At both values of the flag, with no hypothesis: the calculus does not derive $0 =
\Sx\,0 : \NT$ in the empty context, derives no closed element of
$\IdT{\NT}{0}{\Sx\,0}$, and derives no closed element of $\Fin{0}$.
\isastmt{gtm-no-0eqS}
\isastmt{gtm-no-Fin0}
\isalegend{read as in \cref{thm:tc-tm-eval}; \isn{gmlFin}~$0$ is $\Fin{0}$.}
\thmnames{\isn{gtm\_no\_0eqS}, \isn{gtm\_no\_id01}; also \isn{gtm\_no\_Fin0}}{Proof: Appendix~\ref{sec:app-types:tm}.}
\end{thm}

\noindent
At the flag without the natural numbers no rule forms $\NT$, so for
$\Mfin$ the statements about $\NT$ hold vacuously, and of the two
theorems only the statement about $\Fin{0}$ has content there.  For
$\Mc$, the first and third
statements of \cref{thm:tc-tm-con} have other proofs
(\cref{tab:routes}); two of the other proofs of the first, the instances at codes of rows 9 and~10, are unconditional as this one is.
The statement about the identity type is new as
a statement, though it is a short corollary of either of those two,
through reflection.  As further corollaries, a closed
element of $\Fin{k}$ reduces to an element $m_k$ with $m < k$, of a
$\Sigma$-type to a pair, of a sum to an injection, and of an identity
type to $\refl$ (\isn{gtm\_eval\_Fin} and its companions).  The test theory \isn{GTM\_Check}
checks at build time that no headline's proof, here or in
\cref{thm:tc-tm-smith}, contains a consistency
or soundness fact of a host, of the reading at sets or of the
two-valued interpretation; Appendix~\ref{sec:app-types:tm} lists what
else it checks.

The same model reads the explicit transcription without universe
rules, by a direct rule induction (\isn{gtm\_strict\_sound}) rather
than through the comparison interface, since no rule locale covers
the transcription.

\begin{thm}[The transcriptions in the term model; classical]
\label{thm:tc-tm-smith}
With no hypothesis, $\TTsn$ does not derive $0 = \Sx\,0 : \NT$ in the
empty context and derives no closed element of $\IdT{\NT}{0}{\Sx\,0}$;
every closed element of $\NT$ that it derives evaluates, under
weak-head reduction on its own type-free terms, to a unique numeral;
judgmentally equal closed elements of $\NT$ evaluate to the same
numeral; and derivably equal numerals are equal.  The Church-style
$\TTan$ does not derive $0 = \Sx\,0 : \NT$ in the empty context, and
the erasure of each closed element of $\NT$ that it derives evaluates
to a unique numeral.
\thmnames{\isn{gtm\_strict\_no\_0eqS}, \isn{gtm\_strict\_eval\_unique}}{Proof: Appendix~\ref{sec:app-types:tm}.}
\end{thm}

\noindent
These statements are new for the transcription.  Its empty-type
statement is not: the two-valued interpretation proved it earlier
(\cref{thm:tc-phi-smith}), and the
model proves it again (\isn{gtm\_strict\_no\_Fin0}).  The literal transcription $\TTln$ is not
covered: its eliminations have no premise that the motive is a type
over the eliminated type, and the model's case for an eliminator uses
that premise.  Since the explicit transcription derives only what the
literal one derives, non-derivability in the literal one would be the
stronger statement; it is not proved.

\paragraph{What the term model does not give.}  The model gives no
normalization result: beyond the closed elements of $\NT$, the finite
types, $\Sigma$-types, sums and identity types, it says nothing about
how terms reduce, open terms in particular.  It gives no decidability,
of type checking or of judgmental equality.  It does not give
judgmental canonicity, that $\Mc$ derives $c = \Sx^k\,0 : \NT$ when
$c$ evaluates to $k$: the model does not record derivability in the
calculus, and canonicity is not proved.  It covers no universe: neither $\Mu$ nor the transcription
with its universe rules.  And no relation is stated between this
evaluation and the value of the compiled code of
\cref{sec:tcodes,sec:rimp}.

\section{Reading the Type Calculus at Sets}
\label{sec:tsets}

The type calculi have two readings, at sets and at machine codes.  The
reading at sets, the subject of this section, interprets the calculi
of \cref{sec:tcalc} inside
the grounded set calculus \gzf of \cref{sec:gzf}: types become sets,
elements become members, and equality judgments become set equations
that the set calculus derives.  The reading is in the style of the
set-theoretic readings of type theory in which types
are sets, products are sets of functions and identity types are
subsingletons~\cite{werner97sets,aczel99relating}; here it is carried
out for an extensional calculus without universes, inside a
grounded set calculus, with judgmental equality read as derivable set
equality.
The reading has a generic layer over
an abstract interface for sets, which knows nothing of the set
calculus's packages, and an instance at the set calculus.  Its
consistency consequences carry the price of the set packages that the
instance uses, which \cref{sec:price} has already set out.

The section's main results are the reduction of a contradiction of
$\Mc$ to a derivation of $0 = 1$ in the set calculus with infinity
(\cref{thm:ts-reduce}), the consistency of $\Mc$ relative to that of
\gminus\ (\cref{thm:ts-con-rel}), and the reduction of the calculi with
indexed universes to the levels of the set calculus
(\cref{thm:ts-tower-reduce}); \cref{sec:tsets:not} says what the
reading is not.

\subsection{The generic semantic layer}
\label{sec:tsets:gen}

The generic layer is a locale, a bundle of parameters and assumptions
in the sense of \cref{sec:base}, over that interface: a sethood predicate, set equality and membership, a set quantifier,
and an entailment relation in which these behave as the interface's
rules require.  It interprets judgments in \emph{closing-substitution
form}.  A closing substitution $\tau$ for a source context $\Gamma$
assigns to each variable of $\Gamma$ a set expression; $\tau$
\emph{satisfies} $\Gamma$ at a target context $\Delta$ when $\Delta$
derives that each $\tau(i)$ is a member of the translation of the
$i$-th entry, the entry read under the later components of $\tau$.  A
judgment over $\Gamma$ \emph{holds} when, at every well-formed target
context $\Delta$ that extends a fixed base context and at every
closing substitution satisfying $\Gamma$ there, the entailment
derives what the judgment says of the translations:
\begin{itemize}
\item for $\Jty{\Gamma}{A}$: the translation of $A$ under $\tau$ is a
  set;
\item for $\Jel{\Gamma}{a}{A}$: in addition, the translation of $a$
  is a member of it;
\item for the two equality judgments: the corresponding set equation;
\item for $\Jmor{\Delta'}{\sigma}{\Gamma}$: the images of $\sigma$'s
  components satisfy $\Gamma$, componentwise.
\end{itemize}
The base context is empty for the calculi without a universe; the
universe enters through it (\cref{sec:tsets:univ}).

The type and object formers are parameters, one locale per former,
each with the substitution and well-formedness laws of its former and
the laws that the soundness of the former's own rules uses: one for $\Pi$, one for
$\Sigma$, one for $+$, one for the finite types, one for identity, one
for the natural numbers, and one for the universe.  Soundness rests
on one rule induction over the calculus, proved once, before any
semantics.  A \emph{rule locale} assumes each rule of the calculus for
five abstract predicates, one per judgment form; whenever five
predicates satisfy a rule locale, every derivable judgment satisfies
them (Isabelle: \isn{gml\_sound}, \isn{gml\_usound}; classical).  The
generic layer shows that its five semantic
judgments satisfy the rule locale, so every derivable judgment holds
whenever the assumptions of the former locales hold.  The comparison
with Smith's rules (\cref{thm:tc-smith}) and the forward direction of
\cref{thm:tc-smitha} use the same rule locales and the same induction,
but not this layer: they rest on a second semantic layer, a syntactic
reading in an abstract target calculus by pairs of target
substitutions (Appendix~\ref{sec:app-types:smith}).

\subsection{The instance at sets}
\label{sec:tsets:sets}

At sets the formers are set expressions built from the operations of
\gzf.  The finite type $\Fin{k}$ is the von Neumann numeral $k$, built
from the empty set by $x \mapsto x \cup \{x\}$.  The dependent sum
$\SigT{A}{B}$ is the union, over the members $x$ of $A$, of the pairs
$\langle x, y\rangle$ with $y$ in the translation of $B$ at $x$;
the binary sum is the union of two tagged copies.  The product
$\PiT{A}{B}$ is the subset of the power set of $\SigT{A}{B}$
separated by being total and functional on $A$, so its members are
the graphs of the dependent functions.  The identity type
$\IdT{A}{a}{b}$ is the subset of $\{\emptyset\}$ separated by the
equation $a = b$.  The natural numbers $\NT$ are the members of the
infinity set that belong to every inductive subset of it, a
separation by a bounded universal over the power set of the infinity
set.  Abstraction is a replacement.  Application and the eliminators
of $\Sigma$, $+$ and $\NT$ are \emph{descriptions}: unions of
separated sets that pick out the intended member.  The set calculus's
own head steps do not reduce them.

Two bundles of set packages carry the instance.  The interface for
the calculus without the natural numbers lists nine packages, each a
rule of \gzf that holds at every tag set (\cref{sec:gzf}):
extensionality, the empty set, pairing, union, power set, separation
and replacement at derivably decided side conditions, the bounded rule,
and conversion.  The interface for the full calculus adds infinity.
The set calculus meets the first interface at every tag set and the
second at every tag set containing \PInf\ (\isn{gml\_pib\_gzf},
\isn{gml\_nat\_gzf}; classical); both instances are proved directly
from the nine rules and infinity.  The
\emph{dependency cone} of a theorem is the set of mechanized facts its
proof uses, directly or through other facts; test theories compute
cones at build time and compare them against lists of facts that must
or must not occur.  The cones of the two facts of \cref{thm:ts-reduce} below contain none of
the listed foundation, choice and set-level totality rules, at the
level of the interface and of the set calculus's own rule lemmas (test
theory \isn{GML\_Check}): the untagged packages and the infinity tag
are what the instance uses.

\begin{thm}[The reduction to the set calculus; classical]
\label{thm:ts-reduce}
Let the tag set $p$ contain \PInf.  If $\Mc$ derives a closed element
of $\Fin{0}$, or the equation $0 = \Sx\,0 : \NT$, then the set
calculus at $p$ derives $0 = 1$ from no hypotheses.
\isastmt{gml-fin0-ent}
\isastmt{gml-01-ent}
\isalegend{\isn{gml\_der} is $\Mc$, \isn{JEl}~[]~$c$~(\isn{gmlFin}~$0$) is the judgment $c : \Fin{0}$ in the empty context, \isn{JElEq}~[]~\ldots\ the equation $0 = \Sx\,0 : \NT$ there, and \isn{gzf\_ent}~$\mathit{gp}$ is the entailment of the set calculus at the tag set $\mathit{gp}$.}
\thmnames{\isn{gml\_fin0\_ent}, \isn{gml\_01\_ent}}{Proof: Appendix~\ref{sec:app-types:con} (\cref{lem:app-types:reduce}).}
\end{thm}

\noindent
The proof reads the derivation at the empty closing substitution.
The translation of $\Fin{0}$ is the empty set, so a member of it gives
$0 = 1$ by the empty set's rule; the translation of $0 = \Sx\,0$ is the
equation between the empty set and its successor, which the set
calculus refutes.  In
particular the reduction lands in \gminus, the set calculus
with infinity alone.

\subsection{Consistency}
\label{sec:tsets:con}

By \cref{thm:ts-reduce}, this reading reduces the consistency of
$\Mc$ to that of the set calculus with infinity.  The type layer
therefore inherits the warrants of the set calculus (\cref{sec:price}):
two model hypotheses, each giving a consistency theorem, and a
relative form with no model hypothesis.\footnote{The stronger
hypotheses of \cref{sec:price}, such as the full model hypothesis
(\isn{full\_zf\_model}), imply the fixed-point one
(\cref{thm:price-ladder}), so they give the same conclusion.}

These warrants are the price of this reading, not of the consistency
of $\Mc$, which is a HOL theorem with no hypothesis by other routes
(rows 1 to~3, 9 and~10 of \cref{tab:routes}).  This reading is row~4.

\begin{thm}[Consistency under the fixed-point hypothesis; classical]
\label{thm:ts-con}
Under the abstract fixed-point hypothesis of \cref{sec:price:hyp}
(\isn{gz\_fpmodel}, printed in Appendix~\ref{sec:app-hyp}), $\Mc$ derives no closed element of $\Fin{0}$ and
does not derive $0 = \Sx\,0 : \NT$.
\thmnames{\isn{gml\_sets\_consistent}}{Proof: Appendix~\ref{sec:app-types:con} (\cref{lem:app-types:con}).}
\end{thm}

\begin{thm}[Consistency under the class hypothesis; classical]
\label{thm:ts-con-cm}
The same conclusion holds under the tier~2 class hypothesis
\isn{gzcm\_model2} of \cref{sec:price}.
\thmnames{\isn{gml\_sets\_consistent\_cm}}{Proof: Appendix~\ref{sec:app-types:con} (\cref{lem:app-types:con}).}
\end{thm}

\begin{thm}[Consistency relative to \gminus; classical]
\label{thm:ts-con-rel}
If \gminus does not derive $0 = 1$, then $\Mc$ derives no
closed element of $\Fin{0}$ and does not derive $0 = \Sx\,0 : \NT$.
\thmnames{\isn{gml\_sets\_rel\_consistent}}{Proof: Appendix~\ref{sec:app-types:con} (\cref{lem:app-types:rel}).}
\end{thm}

\noindent
The three forms differ only in the warrant.  Neither model hypothesis
has an instance in HOL: the only model given in HOL is the
hereditarily finite model, which has no inductive set
(\cref{thm:price-hf}).  So \cref{thm:ts-con,thm:ts-con-cm} are purely
conditional.  The reduction uses only \gminus, but the two theorems
keep their model hypotheses as stated: the soundness theorem behind
each theorem (\cref{thm:price-sound}) covers every tag set, set-level
totality included.  The form free of model hypotheses is \cref{thm:ts-con-rel},
whose premise is the consistency of one named set calculus, \gminus.

Without the natural numbers the price disappears.

\begin{thm}[Consistency without the natural numbers; classical]
\label{thm:ts-fin}
With no hypothesis: $\Mfin$ derives no closed element of $\Fin{0}$, and
it does not derive the equation $\FinEl{2}{0} = \FinEl{2}{1} : \Fin{2}$
of the two elements of the two-element type.
\thmnames{\isn{gml\_sets\_fin\_consistent}, \isn{gml\_sets\_fin\_neq}}{Proof: Appendix~\ref{sec:app-types:con} (\cref{lem:app-types:fin}).}
\end{thm}

\noindent
The route is the reading at the empty tag set and the consistency of
the set calculus without infinity, a HOL theorem with no hypothesis
through the hereditarily finite model (\cref{thm:price-fin}).  The
second statement is a discrimination test: the reading tells the two
elements of $\Fin{2}$ apart, while the positive control, the reflexive
equation $\FinEl{2}{1} = \FinEl{2}{1} : \Fin{2}$, is derivable
(\isn{gml\_sets\_fin\_eq}).  The theorem is about the 57-rule
calculus $\Mfin$, not about the judgments of $\Mc$ that happen not to
mention $\NT$.

\subsection{One universe}
\label{sec:tsets:univ}

The universe of $\Mu$ is read as a set $u$ held in the base context of
the generic layer: the base context contains the hypotheses that $u$
is a set and that $u$ satisfies the universe formula
$\Univ(u)$ of \cref{sec:univ:levels}.  The formula is a bounded list of closure clauses: $u$ is
transitive and closed under pairing, power set, union and
replacement, and contains the empty set and an inductive member.  The
codes in $\UT$ are read as members of $u$, each code as the same set
expression as the type it decodes to, so that every decoding equation
is read as reflexivity (Appendix~\ref{sec:app-types:con}).  The generic layer then
uses no rule of \gzf beyond those of \cref{sec:tsets:sets}: that the
translations of the formers stay in $u$ follows from the formula's
clauses, as derivations from the base context.

\begin{thm}[Consistency with one universe, under a model hypothesis; classical]
\label{thm:ts-univ}
Suppose a structure satisfying the abstract fixed-point hypothesis
(\isn{gz\_fpmodel}, \cref{sec:price:hyp}), a \emph{model} below, has an
element at which the universe formula is true in the model.  Then $\Mu$ derives no closed element of $\Fin{0}$ and does not
derive $0 = \Sx\,0 : \NT$.  Without the natural numbers: if a
structure satisfying that hypothesis without infinity
(\isn{gz\_fpmodel\_core}) has an element at
which the universe formula without the inductive member is true,
then $\Mufin$ derives no closed element of $\Fin{0}$.
\thmnames{\isn{gml\_u\_consistent}, \isn{gml\_u\_fin\_consistent}}{Proof: Appendix~\ref{sec:app-types:con} (\cref{lem:app-types:ucon}).}
\end{thm}

\noindent
Both statements are purely conditional.  The universe hypothesis is a
hypothesis on an element of the model, not a package of the set
calculus.  The hypothesis asks for a definite property: in every such
model the universe formula has exactly one truth value at each element
(\isn{gml\_psat\_unique}, \isn{gml\_uZ\_psat\_total}).  The second
statement is conditional even though the hypothesis without infinity has an instance
in HOL, the hereditarily finite sets: no hereditarily finite set
satisfies the formula without the inductive member
(\cref{thm:univ-nonder}, part~1).
The universe hypothesis of this subsection is the one-universe case of
the level hypotheses of \cref{sec:univ:sem}, where its expected
instances are discussed; the levels place universes in
front of the set calculus itself as closed axioms, and the next subsection
reads a type calculus with a tower of universes in those levels.

\subsection{Universes indexed by natural numbers}
\label{sec:tsets:tower}

The one universe of $\Mu$ generalizes to a tower, and the levels of
\cref{sec:univ} are its hosts.  This subsection defines a type
calculus with cumulative Tarski-style universes $\Ul{0}, \Ul{1},
\dots$ indexed by natural numbers, relates it to $\Mu$, reads it at
sets, and reduces its consistency to that of a level of the set
calculus.  It is written
$\Mun{n}$ for the calculus with the $n$ universes $\Ul{0}, \dots,
\Ul{n-1}$, and $\Mun{\omega}$ for the calculus with a universe at
every natural number.  Every theorem of the subsection is classical.

\paragraph{The calculus.}
The syntax of $\Mu$ changes in three places: the universe type
$\Ul{l}$ and the decoding $\Tl{l}{a}$ carry a natural number $l$, the
universe's \emph{index}, and there is a new object $\cUl{l}$, the
\emph{code of the universe} $\Ul{l}$.  The other codes are those of
$\Mu$ and carry no index: which universes a code belongs to is a
matter of typing.  The calculus has a \emph{bound} $b$, a natural
number or $\infty$, and a rule that mentions a universe at index $l$
is present only when $l < b$.\footnote{The Isabelle sources call the
index of a type universe its level.  In this paper \emph{level} is kept
for the levels of the set calculus (\cref{sec:univ:levels}); the two
meet in the theorems below, where the calculus with the $n$ universes
of index below $n$ is reduced to level $n$.}  Its rules are the 84 rules of $\Mu$,
the 19 universe rules among them stated at every index $l < b$, with
premises, contexts and conclusion at that one index, and the five new
rules displayed below, 89 in all (Isabelle:
\isn{gmt\_derF}).\footnote{The inductive
definition is generated from the rule table of $\Mc$ and $\Mu$ by a
script, which also checks that the index variables are fresh for the
table.}
\[
\begin{gathered}
\tcR{l' < l < b}{\Jel{\Gamma}{\cUl{l'}}{\Ul{l}}}{cU}
\qquad
\tcR{l' < l < b}{\Jteq{\Gamma}{\Tl{l}{\cUl{l'}}}{\Ul{l'}}}{cUT}
\\[1.2ex]
\tcR{\Jel{\Gamma}{a}{\Ul{l'}} \quad l' \le l < b}{\Jel{\Gamma}{a}{\Ul{l}}}{cum}
\qquad
\tcR{\Jel{\Gamma}{a}{\Ul{l'}} \quad l' \le l < b}{\Jteq{\Gamma}{\Tl{l}{a}}{\Tl{l'}{a}}}{cumT}
\\[1.2ex]
\tcR{\Jeleq{\Gamma}{a}{a'}{\Ul{l'}} \quad l' \le l < b}{\Jeleq{\Gamma}{a}{a'}{\Ul{l}}}{cumEq}
\end{gathered}
\]
The first two say that a lower universe has a code in a higher one,
which decodes to it; the other three are \emph{cumulativity}: an
element of a universe is an element of every higher universe, with the
same decoding, and equal elements stay equal.  As everywhere in these
calculi, the rules have no premise about their context
(\cref{sec:tcalc:syntax}).  The flag for the natural numbers is as in
$\Mu$: $\Munfin{n}$ is the calculus without the eight rules of $\NT$
and the two of its code.  The five rules as generated are in
Appendix~\ref{sec:app-stmts}.

\begin{thm}[The bound, and $\Mu$ as the calculus with one indexed universe; classical]
\label{thm:ts-tower-emb}
The calculus is monotone in its bound.  A judgment is derivable with
universes at every index exactly when it is derivable at some finite
bound.  The map that sends the universe of $\Mu$ to $\Ul{0}$ and its
decoding to the decoding at index~$0$ sends every derivable judgment
of $\Mu$ to a derivable judgment at every positive bound; and at one
universe the converse holds: a judgment of $\Mu$ is derivable exactly
when its image is derivable in $\Mun{1}$.  The same holds without the
natural numbers.
\thmnames{\isn{gmt\_derF\_mono}, \isn{gmt\_derF\_inf\_iff}, \isn{gmt\_of\_gmu}, \isn{gmt\_one\_iff}}{}
\end{thm}

\noindent
So $\Mun{1}$ derives, on the image of the embedding, exactly the
judgments of $\Mu$.  The converse direction collapses the index
annotations (\isn{gmt\_col\_der1}); it is stated at one universe only.
At two universes the proof does not carry over (argued, not
mechanized): the collapse sends every universe code to the code
$\dot{\mathrm{N}}_0$ of $\Fin{0}$, so the collapse of rule cUT is the
equation $\TdT{\dot{\mathrm{N}}_0} = \UT$, which is not expected to be
derivable in $\Mu$.  The second
statement of the theorem is a finite-support property: a derivation
uses finitely many universe indices (\isn{gmt\_derF\_fin\_support}).  A scoping
invariant shows that a judgment that mentions a universe at or above
the bound is not derivable (\isn{gmt\_sc\_sound}; for instance
$\Ul{1}$ is not a type of $\Mun{1}$).\footnote{Not stated for this
calculus: presupposition, uniqueness of typing or its failure,
conservativity over $\Mu$ beyond the equivalence at one universe,
normalization, and any comparison with a published formulation of type
theory with cumulative universes.}

\paragraph{The reading at sets.}
The generic layer of \cref{sec:tsets:gen} reads the calculus as it
reads $\Mu$, with a family of sets in place of the one set $u$: the
universe $\Ul{l}$ is read as the $l$-th member of a family held in the
base context, a code is read as the same set expression as the type it
decodes to, so that the decoding $\Tl{l}{a}$ is read as the reading of
$a$ whatever the index, and the code $\cUl{l}$ is read as the set that
reads $\Ul{l}$.  Every decoding equation, the two new ones included,
is then read as reflexivity.  Beyond the obligations of the one
universe at each index, the layer asks two things of the family
(the locale \isn{gmt\_fu}): a lower member of the family is a member
of a higher one, which reads the rule cU, and a member of a lower
member is a member of a higher one, which reads cumulativity.  At
sets the family is the list of projections of one tuple of $n$ sets,
and the two obligations hold when each set of the tuple satisfies the
universe formula and is a member of the next: the first is the chain
itself, and the second is the transitivity of a universe.

\begin{thm}[The reduction to a level; classical]
\label{thm:ts-tower-reduce}
With no hypothesis, for every $n$: if $\Mun{n}$ derives a closed element of $\Fin{0}$, or
the equation $0 = \Sx\,0 : \NT$, then level $n$ of the set calculus at
the tag set $\{\PInf\}$ derives $0 = 1$ from no hypotheses.  If
$\Munfin{n}$ derives a closed element of $\Fin{0}$, then level $n$ at
the empty tag set derives $0 = 1$ from no hypotheses.
\thmnames{\isn{gmt\_gtg\_reduce}, \isn{gmt\_gtg\_reduce\_fin}}{Proof: Appendix~\ref{sec:app-univ:types}.}
\end{thm}

\noindent
This is \cref{thm:ts-reduce} with $n$ universes on the left and level
$n$ on the right; at $n = 0$ the right side is the set calculus
itself.  Its
proof opens the level's axiom by existential elimination into a
context in which $n$ expressions are sets that satisfy the universe
formula, each a member of the next, and applies the reading at that
context; no rule of the set calculus produces a universe.  As for \cref{thm:ts-reduce}, the tag set has neither set-level
totality nor tagged foundation.

\begin{thm}[Consistency under the level hypotheses; classical]
\label{thm:ts-tower-con}
Under the level-$n$ model hypothesis of \cref{sec:univ:sem}, $\Mun{n}$
derives no closed element of $\Fin{0}$ and does not derive $0 =
\Sx\,0 : \NT$.  Under the hypothesis that a structure satisfying the abstract
fixed-point hypothesis of \cref{sec:price:hyp} contains an
\emph{omega-sequence of universes}, elements $U_0, U_1, \dots$ at each of which the universe
formula is true, each a member of the next, or
under the universe-axiom hypothesis, $\Mun{\omega}$ derives neither.
\thmnames{\isn{gmt\_consistent\_N}, \isn{gmt\_consistent\_W}, \isn{gmt\_consistent\_A}; also \isn{gmt\_chainW}}{}
\end{thm}

\noindent
The first statement is \cref{thm:ts-tower-reduce} with the soundness
of the level (\cref{thm:univ-sound}).  The statements at
$\Mun{\omega}$ follow from the first by finite support: the calculus
with a universe at every index is consistent as soon as the structure
has chains of every finite length (\isn{gmt\_consistent\_all}), which
an omega-sequence gives, and which the universe axiom gives through an
omega-sequence (\isn{gmt\_axA\_chainW}, by a function obtained from
HOL's choice principle).  No instance of any of these hypotheses
is constructed, so the theorem is purely
conditional, and so are the conditional statements of
\cref{thm:ts-tower-self} below.

Three further facts place the theorem.  At one universe it gives the
first statement of \cref{thm:ts-univ} again, by a second route through
the embedding of \cref{thm:ts-tower-emb} (\isn{gmt\_u\_consistent}; the
statement is identical, checked at build time, and the earlier proof
is not used).  Without the natural numbers, $\Munfin{n}$ derives no
closed element of $\Fin{0}$ under the level-$n$ hypothesis without
infinity (\isn{gmt\_consistent\_fin\_N}); that hypothesis asks its
universes to satisfy the full universe formula, with the inductive
member, so the statement does not give back the second statement of
\cref{thm:ts-univ}, whose hypothesis is the formula without that
clause.  And with no universe and no natural numbers, the consistency
is unconditional:

\begin{thm}[No universe, no natural numbers; classical]
\label{thm:ts-tower-zero}
With no hypothesis, $\Munfin{0}$ derives no closed element of $\Fin{0}$.
\thmnames{\isn{gmt\_zero\_fin\_consistent}}{}
\end{thm}

\noindent
This is the analog, for the indexed calculus at the bound~$0$, of the
first statement of \cref{thm:ts-fin} for $\Mfin$; the two calculi
are different inductive definitions, and no embedding of $\Mfin$ into
the indexed calculus is mechanized.  The route is the reduction at $n = 0$ and the consistency
of the set calculus without infinity (\cref{thm:price-fin}).  Nothing
unconditional follows by this route once the natural numbers are
present, since the reduction then lands at a tag set with \PInf.

\paragraph{Is a universe's code an element of that universe?}
The rule cU gives $\cUl{l'} : \Ul{l}$ only for $l' < l$.  Whether the
calculus derives $\cUl{l} : \Ul{l}$ depends on the context, and the
three known facts are of three different kinds.

\begin{thm}[Self-membership of a universe code; classical]
\label{thm:ts-tower-self}
With no hypothesis: if $\Mun{n}$ derives $\cUl{l} : \Ul{l}$ in the
empty context, then level $n$ of the set calculus at the tag set
$\{\PInf\}$ derives the closed sentence $\sex x.\, x \smem x$ from no
hypotheses.  Under the level-$n$ model hypothesis, $\Mun{n}$ does not
derive $\cUl{l} : \Ul{l}$ in the empty context; under an omega-sequence
of universes, $\Mun{\omega}$ does not.
\thmnames{\isn{gmt\_gtg\_self}, \isn{gmt\_no\_self\_N}, \isn{gmt\_no\_self\_W}}{}
\end{thm}

\noindent
Under the model hypotheses the judgment is thus shown not derivable in
the empty context, by a semantic argument: the reading makes a
universe and its code the same set, so the judgment would give a
derivation of ``some set is a member of itself'' at the level; the
soundness of the level makes that sentence true in the structure; and
the structure's law of $\in$-induction, applied to the formula ``$v$
is not a member of $v$'', makes it false (\isn{gmt\_no\_self\_mem}).
No foundation rule of the set calculus is used.  The instances with
content are those with $l < n$; for $l \ge n$ the judgment is
underivable by scoping.  The forms without the natural numbers and at
chains of every finite length are \isn{gmt\_no\_self\_fin\_N} and
\isn{gmt\_no\_self\_all}.

\begin{rem}[Self-membership in a nonempty context; argued, not
  mechanized]
\label{rem:ts-tower-self}
The statement ``no universe is an element of itself'' does not hold
without qualification.  In a context with an identity hypothesis
between two distinct universe codes, the calculus derives
self-membership, because its identity type is extensional.  With three
universes, in the context of one assumption of type
$\IdT{\Ul{2}}{\cUl{1}}{\cUl{0}}$: reflection gives $\cUl{1} = \cUl{0} :
\Ul{2}$; the congruence of decoding gives $\Tl{2}{\cUl{1}} =
\Tl{2}{\cUl{0}}$; the rule cUT, used twice, gives $\Ul{1} = \Ul{0}$;
the rule cU gives $\cUl{0} : \Ul{1}$; and conversion gives $\cUl{0} :
\Ul{0}$.  Under the model hypotheses the reading gives such a context
no closing substitution, so the derivation does not conflict with
\cref{thm:ts-tower-self}.  In the empty context and with no model
hypothesis, whether $\cUl{l} : \Ul{l}$ is derivable is open.
\end{rem}

\subsection{What the reading at sets is not}
\label{sec:tsets:not}

The general limits of the type layer are those of the scope paragraph
of \cref{sec:intro}; what follows is specific to the reading at sets.
The reading at sets is a semantics of derivability.  An equality
judgment is read as a set equation that the set calculus derives, not
as a conversion or a computation.  The reading validates every rule of
$\Mc$; the computation rules ($\beta$, $\eta$ and the recursor
equations) hold in it as set equations that the set calculus derives
(\isn{gml\_interp}).  The reading does not perform them: the
eliminators are descriptions,
which the set calculus's head steps do not reduce, so the reading
computes nothing.  It gives neither a value for a closed element of
$\NT$ nor a decision procedure for judgments.  The reading
is an interpretation of the rule table of $\Mc$ in a grounded set
calculus, and it yields the consistency statements above, each under
its named warrant.

\section{One System, and a Map of Consistency}
\label{sec:one}

This section states the paper's main result as one theorem
(\cref{thm:one}): grounded reasoning and the classical set-theoretic
reasoning of \zfc\ are available in a single system, and that system is
consistent under a model hypothesis.  The theorem composes results of
the sections so far, on the set calculus, the translation, the model
hypotheses, the consistency sentence, the universes and the reading of
the type calculus at sets, and uses nothing from the later sections.
The second subsection maps what is known about the consistency of
every system of the paper (\cref{sec:table:con}); that map looks ahead
to the reading at codes of \cref{sec:tcodes} and to the
rule-implication host of \cref{sec:rimp}, and says so at each place.

\subsection{One system}
\label{sec:table:one}

The tag sets of the set calculus (\cref{sec:gzf}) and its levels
(\cref{sec:univ}) have a largest system, and the
results of \cref{sec:gzf,sec:transl,sec:adopt,sec:tsets,sec:univ} hold
together in it.  It is the set calculus at the tag set of all five
packages (\PSati, \PNind, \PFound, \PInf\ and \PRecS;
\isn{hyb1\_full\_recs\_UNIV}) at the level $\lvA$ with the universe
axiom: one fixed derivability relation.  This paper calls this
calculus \hga\ (hybrid grounded arithmetic).  The session \isn{Hybrids\_One} restates the results at
this relation; every proof composes facts of the earlier sections.

\begin{thm}[One system; classical]
\label{thm:one}
Let $\vdash^{1}$ be derivability in \hga, the set calculus with all
five packages at the level $\lvA$.
\begin{enumerate}
\item \emph{Grounded arithmetic.}  Every judgment that \rga\ derives,
  with its hypotheses, is derived by $\vdash^{1}$.
\item \emph{Classical set theory.}  $\vdash^{1}$ derives the
  translation of every closed theorem of the coded \zfc\ that has a
  well-formed proof (\cref{thm:transl-embed}), and likewise for \zf,
  with the choice flag unset.
\item \emph{Consistency sentences.}  $\vdash^{1}$ derives the
  consistency sentence $\ConS$ of the coded \zfc\ checker, which is
  exact: it is true in the omega model exactly when the coded \zfc\ has
  no well-formed proof of a contradiction
  (\cref{thm:adopt-con,thm:adopt-exact}).  It also derives the
  consistency sentence of that checker extended by the coded universe
  axiom (\cref{thm:univ-con}), for which no exactness fact is
  mechanized.  Both sentences are about the coded classical theory,
  not about the system $\vdash^{1}$.
\item \emph{Types.}  $\vdash^{1}$ meets the interface at which the
  universe-free type calculus $\Mc$ is read at sets (\cref{sec:tsets}),
  so each derivable judgment of $\Mc$ has its reading derived by
  $\vdash^{1}$.  A contradiction of either type calculus reduces to
  $0 = 1$ of the system: if $\Mc$, or $\Mun{\omega}$, the calculus
  with indexed universes that has a universe at every natural number
  (\cref{sec:tsets:tower}), derives a
  closed element of $\Fin{0}$ or the equation $0 = \Sx\,0 : \NT$, then
  $\vdash^{1}$ derives $0 = 1$.
\item \emph{Soundness under a hypothesis.}  (a)~Under the full model
  hypothesis of \cref{sec:price:hyp} for a structure that satisfies
  the universe axiom (\isn{gtg\_axA}: every element is a member of a
  universe), $\vdash^{1}$ does not derive $0 = 1$, and every closed
  sentence of \rga's language that $\vdash^{1}$ derives from no
  hypotheses is true in the omega model.  (b)~Under the universe-axiom
  hypothesis of \cref{sec:univ:sem} (\isn{gtg\_modelA}), $\vdash^{1}$
  does not derive $0 = 1$; the conclusion about arithmetic holds if in
  addition the evaluation agrees with the omega model on arithmetic
  (\isn{gzf\_evalO}).
\end{enumerate}
\isastmt{hyb1-rga}
\isastmt{hyb1-ConS}
\isalegend{\isn{gtg\_ent}~\isn{UNIV}~\isn{TwA} is $\vdash^{1}$, the entailment at the set of all five tags and the level $\lvA$; \isn{prf\_derives.entails}~\isn{rga.derives} is \rga's entailment; and the sentence in the second display is $\ConS$, the consistency sentence (\isn{ConOf}) of the checker at the table \isn{cz\_tblZFCS}, at the code \isn{cz\_badE} of $\neg(v_0 = v_0)$.}
\thmnames{\isn{rga\_syntax.hyb1\_rga}, \isn{rga\_syntax.hyb1\_zfc}, \isn{rga\_syntax.hyb1\_ConS}, \isn{rga\_syntax.hyb1\_ConUA}, \isn{rga\_syntax.hyb1\_types}, \isn{rga.hyb1\_sound}, \isn{gzf\_eval.hyb1\_sound\_full}}{}
\end{thm}

\noindent
So grounded reasoning and classical set-theoretic reasoning coexist in
one system: the derivations of \rga\ (part~1) and the translated
theorems of \zfc\ (part~2) are derivations of one relation, and that
relation is consistent under either hypothesis of
part~5.  Part~1 holds for \oga\ as well as for \rga: every judgment
that \oga\ derives, with its hypotheses, is derived by $\vdash^{1}$
(\cref{thm:one-oga} of \cref{sec:pgfront:ati}, where the rule that
\oga\ adds to \rga\ is derived; classical).

The two hypotheses of part~5 differ in where they ask for the
set-theoretic laws.  The full model hypothesis of clause~(a) asks for them at every HOL
predicate and function.  The universe-axiom hypothesis of clause~(b) asks
for the first-order laws outright, for separation, replacement, choice
and membership induction at the sections of an abstract evaluation,
and for every element to lie in a universe.  Clause~(a) is a special
case of clause~(b): from the hypotheses of clause~(a) the proof
derives the hypothesis of clause~(b) and the agreement premise, at the
inductive evaluation (classical; a step inside the proof of
\isn{hyb1\_sound\_full}, not a named statement).

Part~5 is all that the theorem says about the consistency of
$\vdash^{1}$, and no consistency theorem without a hypothesis reaches
this system: the unconditional consistency theorems for the set calculus hold
at tag sets without the infinity package (\cref{thm:price-fin}).  The
hypotheses of part~5 are not instantiated in HOL
(\cref{rem:price-noinst}).  Every instance of the hypothesis of clause~(a) is, up to isomorphism, a
structure $(V_\kappa, \in)$ with $\kappa$ an inaccessible limit of
inaccessible cardinals, by a partly mechanized argument
(\cref{thm:univ-zermelo} and the argument after it).  The converse, and
the same description for clause~(b), are predictions
(\cref{sec:univ:sem}).

The system is not classical at every sentence.  \rga\ derives $0 = 1$
from the decidedness $\dec{L}$ of its Liar sentence $L$, the fixed
point of negation (\cref{sec:base:rga}), so by part~1, under either
hypothesis of part~5, $\vdash^{1}$ does not derive $\dec{L}$.  And
where part~5 gives the conclusion about arithmetic, $\vdash^{1}$
derives the decidedness of no closed sentence of \rga's language that
has no value in the omega model, the Liar among them (classical: a
composition of HOL theorems, not stated as one theorem;
\isn{rga\_liar\_lem\_explosive}, \isn{omv\_liar\_unvalued}).

Three other limits stand beside the theorem.  First, the system
$\vdash^{1}$ is not proof-grounded in the sense of
\cref{sec:base:cat}, by a theorem with no model or consistency
hypothesis (below,
\cref{thm:one-not-pg}; classical); the proof uses arithmetic
totality, derived from infinity, number induction and foundation
(\cref{thm:gzf-ati}), and not set-level totality.  What
part~5 does give is that, under its hypotheses, the closed theorems of
$\vdash^{1}$ in \rga's language are true in the omega model.  Second,
the type calculi are read in the system and are not part of its
rules; the limits of that reading are in
\cref{sec:tsets:not}.\footnote{In the generated statement
\isn{hyb1\_types} (Appendix~\ref{sec:app-stmts}), the first line is the interface (the locale
predicate \isn{gml\_nat} at the system's derivability); the reading of
derivations is the locale's theorem at this instance.}  Third, the strict
rule-implication, the package of \cref{sec:rimp} below, is not combined
with the system: the
host of that section extends \rga, and no calculus with both the set
packages and the rule-implication is defined in this paper.

\subsection{A map of consistency}
\label{sec:table:con}

What is known about the consistency of the systems of this paper has
three grades.  Some entries concern a host that a later section
defines: \rga\ extended by the strict rule-implication at a table of
constants (\cref{sec:rimp}).

\emph{Outright.}  \rga\ is consistent by a HOL theorem with no
hypothesis (\isn{rga\_consistent}~\cite{rga-paper}), and so are the
rule-implication host of \cref{sec:rimp} at every table
(\cref{thm:sri-cons}; at the type-layer table
\isn{grk\_consistent}, \cref{thm:grk-tab}) and the set calculus at
every tag set without the infinity package
(\cref{thm:price-fin}).

\emph{Under a stated model hypothesis.}  Every tag set with the
infinity package and every level with a universe is consistent under a
hypothesis about a structure of sets, and the paper has no weaker
warrant for them (\cref{thm:price-sound,thm:univ-sound}).  The instances are $(V_\kappa, \in)$ with $\kappa$
inaccessible for the hypotheses of \cref{sec:price:hyp}, with
inaccessible cardinals below $\kappa$ for the levels, and as stated
after \cref{thm:one} for the level $\lvA$: a partly mechanized
argument for the instances of the full model hypothesis
(\cref{thm:univ-zermelo}), and a prediction for the others.  None of these hypotheses
is provable in HOL unless \zfc\ is inconsistent (argued;
\cref{rem:price-noinst}).  The full model
hypothesis alone already gives that the coded
\zfc\ has no well-formed proof of a contradiction (classical: a
composition of HOL theorems, not stated as one theorem): the set calculus
derives $\ConS$ (\cref{thm:adopt-con}), its closed arithmetic theorems
are true in the omega model under the hypothesis
(\cref{thm:price-arith}), and $\ConS$ is exact
(\cref{thm:adopt-exact}).

\emph{A lower bound that is a theorem.}  If the set calculus with
set-level totality and infinity does not derive $0 = 1$, then the
coded \zfc\ has no well-formed proof of a contradiction
(\cref{cor:transl-con}; classical).  Where the consistency strength of these systems lies is a prediction:
above that of \zfc\ where the calculus derives $\ConS$
(\cref{sec:adopt}), and at most that of \zfc\ with an inaccessible
cardinal for the tag sets, with $n + 1$ inaccessible cardinals for the
level $n$, and with an inaccessible limit of inaccessible cardinals
for the level $\lvA$ and so for \hga\ (all predictions).

Beside the three grades stand relative bounds from above.  The upper
bounds that the paper has are relative-consistency statements proved
in HOL (classical), each for a named part of the set calculus or of the
type calculi.  The set calculus
without the packages for set-level totality, infinity and set-valued
recursion is interpreted in every calculus with \rga's rules: if such a
calculus, \rga\ itself for instance, derives no $0 = 1$, neither does
the set calculus at these tag sets (\cref{thm:price-rga}).  In the same
way, the reading of the universe-free type calculus at sets bounds its
consistency by that of the set calculus with infinity alone
(\cref{thm:ts-con-rel}), and the consistency of its sub-calculus with
products over positive domains is proved from \rga's
(\cref{thm:tk-con}, in \cref{sec:tcodes} below).  Apart from these
relative-consistency bounds, no upper bound, no ordinal analysis and
no equiconsistency is claimed; in particular none is claimed for the
set calculus with infinity or with set-level totality, or for the
hosts of the type calculi.

G\"odel's second incompleteness theorem is mechanized for
\rga~\cite[\isn{rga\_goedel2}]{goedel-paper} and, in the companion
paper, for the rule-implication hosts with the fixed-point
rule~\cite[theorem ``Second incompleteness at finite
tables'']{siga-paper}.  It is mechanized for no tag set and no level of
the set calculus, and not for the rule-implication host of this paper
(\cref{sec:rimp}), which has no
fixed-point rule.  Whether a level with a universe derives a consistency sentence
of the level below, or of the set calculus, is open
(\cref{sec:univ:not}): it would use a checker for the set calculus,
which the paper does not have.

\section{Reading the Type Calculus at Codes}
\label{sec:tcodes}

The reading at codes, the second of the two readings of the type
calculi, is a formalized partial-equivalence realizability
interpretation of the calculus in an arithmetic host.  It stands in the
line of formalized realizability: the hereditarily effective operations
of Kreisel and Troelstra~\cite{troelstra73metamathematical}, Beeson's
recursive models of constructive theories~\cite{beeson82recursive,beeson85foundations},
and Smith's interpretation of Martin-L\"of's type theory, which Smith
describes as a formalized realizability
interpretation~\cite{smith84interpretation}.  Its relations follow the
operational semantics by partial equivalence relations of Allen and
Harper~\cite{allen87nontype,harper92constructing}, but here they are
formulas of the host, not sets of a classical metatheory.  An element
becomes the code of a program for a small machine, and a type becomes
a relation between codes, given by a host formula.  A \emph{host} is a
calculus with \rga's rules in which these formulas are derived, and a
\emph{reading} interprets each judgment of the calculus as a family of
host derivations.  What is new is the kind of host: its implication
can be introduced only at a decided hypothesis, as in \rga, while the
product clause of the reading is an implication.  The paper treats
that obstruction in three ways.

The reading has three instances, one per treatment.  In \rga, a guard
restricts products to positive domains, where the hypothesis is
decided; in a host with arithmetic totality, every hypothesis is
decided and the reading covers the whole universe-free calculus.  The
third instance, in \cref{sec:rimp}, reads the whole universe-free
calculus in \rga\ extended by the strict rule-implication (\sri) at
the type-layer table, the host $\rgaRIM$, with no
guard and no totality rule.  This section presents the first two.
Its main results are the reading of the sub-calculus $\Mpos$ in \rga\
(\cref{thm:tk-soundP}) and of $\Mc$ in every host with arithmetic
totality (\cref{thm:tk-soundT}), each with the numeral values of the
compiled codes of closed elements of the natural numbers
(\cref{thm:tk-codeval}; \cref{thm:tk-codevalT} in omega-sound
hosts).  The
three instances have different \emph{warrants} (the facts their
consistency and value results rest on), and \cref{sec:table} sets
them side by side.  As in \cref{sec:tcalc}, the reading is a
provability account; the paper-wide scope of the type layer is stated
in \cref{sec:intro} and in the reading guide of \cref{sec:table}.  A
value below is always the numeral value of a compiled code under the
machine.

\subsection{The machine and the compiled codes}
\label{sec:tcodes:machine}

The machine is the applicative machine of the sets paper's section
``Function types''~\cite{gset-paper}, extended by a row for closures.
Its codes are numbers.  A code is an application node
$\cmapp{a}{b}$, a constant (the combinators $K$ and $S$, the
successor, and the recursor), a numeral, a partial application of
one of these constants, or a \emph{closure} $\langle q, e\rangle$
pairing the code $q$ of a body with an environment $e$, a coded list
of codes.  These are twelve head classes.  The machine is a stack
machine: an application node pushes its argument, and every other head
consults a closed primitive recursive table with the top frame.  The
closure row instantiates the body with the environment and the
argument by one explicit primitive recursive pass over the body code,
with no choice operator.  The \emph{value relation} $\Val(c, n)$ says
that the machine started at the code $c$ reaches the numeral $n$; it
is a formula of \rga: an existential, over a step count, of an
equation.  Every law of the machine used below is a derivation in \rga, at
open codes where the law is stated so, and none uses arithmetic
totality.  The data fragment of the sets
paper~\cite[section ``Function types'']{gset-paper} is reused: its
relation at $\NT$ and its value lemma appear in the statements and
proofs below.\footnote{Since the closure row changes the machine's
table, those names now denote the twelve-row machine.}

\emph{Closure conversion} compiles an object of the calculus, after
erasure of its annotations, to a code: $\Cc{t}{\rho}$ is the code of
the erased object $t$ at the environment $\rho$, a list of codes for
its free variables.  A $\lambda$-abstraction compiles to a closure
over its body, zero to the numeral $0$, and the successor to an
application of the machine's successor.  For a closed object, $\Ccl{t}$
is its code at the empty environment.

\subsection{The partial-equivalence reading}
\label{sec:tcodes:per}

Each erased type $X$ has a relation $\per{X}(\tau, \rho; z, z')$
between two codes $z, z'$, an \rga formula defined by recursion on
$X$ (the substitution $\tau$ and the environment $\rho$ read the
type's free variables).  The relations are fixed formulas, the same in
every host:
\begin{itemize}
\item at $\NT$: some $v$ is the value of both codes;
\item at $\Fin{n}$: some $v < n$ is the value of both codes;
\item at $\IdT{A}{a}{b}$: the relation of $A$ relates the codes of $a$
  and $b$, and the two element codes $z, z'$ have the value $0$;
\item at $\SigT{A}{B}$ and $A + B$: componentwise, the second
  component of a pair read at the environment extended by the first
  projection, and the injections tagged by the values $0$ and $1$;
\item at $\PiT{A}{B}$: for all codes $x, x'$ and every $w$, the
  \emph{hypothesis} on $(x, x', w)$ implies the relation of $B$ at the
  applied codes $\cmapp{z}{x}$ and $\cmapp{z'}{x'}$ (the witness $w$ is
  used only at positive domains; see below).
\end{itemize}
The hypothesis of the product clause is the one place where an
implication occurs.  A type is \emph{positive} when it is built from
$\NT$, the finite types and identity over positive types by $\Sigma$
and $+$, never by $\Pi$.  The word refers to this absence of products,
not to strict positivity in the sense of inductive definitions.  At a
positive domain $A$ the hypothesis is a
\emph{witnessed matrix}: a decided formula saying that the codes $x,
x'$ reach the values that the relation of $A$ asks for, at step counts
packed in the witness $w$.  At a domain that is not positive, the
hypothesis is the relation of $A$ itself.  Identity is read
extensionally: $\refl$ compiles to the numeral $0$, and the reading
says nothing about identity proofs beyond their value.

A judgment \emph{holds} in the reading when its erased context is
valid, its types are \emph{generic}, and for every host context
$\Theta$ and every pair of related closings of the context, the host
derives at $\Theta$ the relation instance at the compiled codes.
A type is generic when its relations are symmetric and transitive and
transport between related closings, hereditarily through the
components, and the guard below admits every product domain.  So a
judgment that holds is a family of host derivations, one for each
$\Theta$ and each closing.  The
quantification over host contexts makes the reading resemble a
Kripke-style logical relation, with host contexts as worlds (an
analogy): the proofs of the product clause pass to a context extended
by the clause's bound variables and hypothesis.  The closings are numeric at $\Theta$:
their entries are derivably numbers there.

\paragraph{The host locale.}  A host is an entailment relation with a
\emph{guard} on product domains.  Beyond the rules of \rga\
(\cref{sec:base}) and the rule that hypotheses that are not well formed
may be discarded, the locale assumes two things.

\begin{defi}[The host locale's assumptions]
\label{thm:tk-host}
The guard is stable under type substitution, and at a guarded domain
$X$ the hypothesis of the product clause is derivably decided, at
every well-formed context, for numeral-typed arguments, witness and
environment.
\thmnames{\isn{gmk\_host\_axioms}}{Discussed in Appendix~\ref{sec:app-codes:guards}.}
\end{defi}

\noindent
No law of the machine or of the codes is assumed: those are derivations
in \rga, which every host contains.  Only the entailment and the guard
vary.

\paragraph{The guard-parametric calculus.}  The calculus
$\Mg{g}$ (Isabelle: \isn{gml\_derGF}) is $\Mc$ with the premise $g(A)$
added to the six rules of $\Pi$ that introduce or compare products
over a domain $A$: formation and its congruence, abstraction, $\xi$,
$\beta$ and $\eta$; the formation congruence, which compares the
domains $A$ and $A'$, gets both premises $g(A)$ and $g(A')$.  Every other rule is unchanged, including
application and the eliminators.

\begin{thm}[The trivial guard; classical]
\label{thm:tk-guard}
At the guard that admits every type, the guard-parametric calculus is
$\Mc$.
\thmnames{\isn{gml\_derGF\_True}}{Proof: Appendix~\ref{sec:app-codes:generic}.}
\end{thm}

\noindent
The \emph{positive-domain sub-calculus} $\Mpos$ (Isabelle:
\isn{gml\_derP}) is the guard-parametric calculus at the guard of
positivity.

\begin{defi}[Positivity of source types]
\label{thm:tk-pos}
$\NT$ and the finite types are positive; identity is positive when its
type is; $\Sigma$ and $+$ are positive when both components are; a
product is never positive.
\thmnames{\isn{gml\_pos}}{Its erased form in Appendix~\ref{sec:app-codes:defs}.}
\end{defi}

\noindent
Every derivation of $\Mpos$ is one of $\Mc$ (\isn{gml\_derP\_der}).
Soundness of the reading is one rule induction in the generic form,
for every host meeting the locale, at its guard
(\isn{gmk\_soundG}).

\paragraph{The former-parametric interface.}  The generic induction is
stated once more abstractly.  In the product clause, the implication
from the hypothesis to the codomain's relation is replaced by an
abstract \emph{former} $\mathit{imp}(D, x, x', w, \vec e, b)$: $D$ is
the domain under the closing with its free object variables renumbered
densely (the \emph{canonical datum}), $x, x', w$ are the three
variables that the clause binds, $\vec e$ are the environment entries
at the domain's free object variables, and $b$ is the codomain's
relation.  The relation formulas $\per{X}$ become formulas with the
former as a parameter.  The interface \isn{rim\_host}, stated next,
collects what the induction assumes of the host and of the former.  Its
calculus has the strip property over a \emph{signature extension} of
\rga's syntax, that is, a well-formedness predicate and a head-step
relation that contain \rga's (both in \cref{sec:base:gcalc}).  The
former's \emph{introduction rule} concludes
$\mathit{imp}(D, x, x', w, \vec e, b)$ from a derivation of $b$ under
the product clause's hypothesis, at a guarded domain and when
$x, x', w$ and $\vec e$ are derivably numbers.

\begin{defi}[The former-parametric interface]
\label{thm:tk-rimhost}
A host for the former-parametric reading is a calculus with \rga's
rules and the strip property over a signature extension of \rga's
syntax, with number
induction at every body of the signature, a guard stable under type
substitution, and a former that commutes with substitution, preserves
well-formedness, and has modus ponens and, at guarded domains under
number premises, the introduction rule.  The unguarded interface has no
guard.
\thmnames{\isn{rim\_host}, \isn{rim\_host\_top}}{In full in Appendix~\ref{sec:app-codes:defs}.}
\end{defi}

\noindent
\rga's implication from the hypothesis to the body is one former
(\isn{rim\_impR}), and at it the parametric relation is exactly the
relation $\per{X}$ of this section (\isn{rim\_per\_R}).  The two
instances below are the interface at that former: the host locale
gives the introduction rule through the deduction theorem at the
decided hypothesis.  The first instance's soundness theorem is the
interface's theorem at that former, and the second instance's
(\cref{thm:tk-soundT}) is also obtained that way, with the same
statement (\isn{gma\_soundT\_top}).  Every judgment derivable in
$\Mc$ over a valid context holds in the reading in every host meeting
the unguarded interface (\isn{rim\_soundT}).  The third instance
(\cref{sec:rimp}) uses a different former, a rule-implication
constant whose rules are those of the interface.

\subsection{Instance 1: \texorpdfstring{\rga}{RGA} at the positivity guard}
\label{sec:tcodes:rga}

In every calculus with \rga's rules that admits discarding ill-formed
hypotheses, positivity meets the host locale (\isn{gmk\_host\_pos};
classical): the witnessed matrix is decided by \rga's rules, with no
totality principle.  The instance at \rga's own entailment gives the
following.

\begin{thm}[Soundness in \rga; classical, each instance a derivation in \rga]
\label{thm:tk-soundP}
Every judgment derivable in $\Mpos$ over a context whose entries are
types derivable in $\Mpos$ over the entries below holds in the
reading in \rga: for every \rga context and every pair of related
closings, \rga derives the relation instance at the compiled codes.
\isastmt{gmk-soundP}
\isalegend{\isn{gml\_derP} is $\Mpos$; the second hypothesis is the condition on the context of the judgment $J$; and \isn{gmk\_holds}~$J$ (here at \rga) says that $J$ holds in the reading.}
\thmnames{\isn{gmk\_soundP}}{Proof: Appendices~\ref{sec:app-codes:generic} and~\ref{sec:app-codes:guards}.}
\end{thm}

\noindent
The theorem is a HOL schema over judgments; \rga derives each instance,
not the schema.  It is not vacuous: at the empty context the closings
are trivially related, so closed judgments give derivations at the
empty context, and open judgments instantiate at closings by numeral
codes.  The reading also refutes things: the controls below and
\cref{thm:tk-con} rest on refutations of relation instances.

What the proof uses is checked at build time by a test theory
(\cref{sec:tsets:sets}): the build fails when a listed fact required in
the theorem's dependency cone is missing or a listed excluded fact is
present.\footnote{Controls in each test theory show that the tests
cited in this section fire on cones known to break them.  The tests
match listed names, or in some theories theory-name prefixes, so a
claim of absence is a claim about the listed facts.}  Here the test theory
\isn{GMK\_CheckS} checks that the cone of the theorem contains none of
a list of twenty-four facts: the totality rule \ati\ in its forms
(\isn{ir\_allTI} and two more), omega-soundness (\isn{omega\_sound},
\isn{rga\_omega\_sound}, \isn{ati\_M\_sound}), ground induction, the
bivalence rules, a decided-arithmetic shortcut, \rga's soundness,
completeness, consistency and witness theorems (\isn{rga\_sound},
\isn{rga\_open\_iff}, \isn{rga\_complete\_open},
\isn{rga\_consistent}, \isn{rga\_not\_all\_witness}), the
closed-numeral evaluation of compiled codes, and the decided forms and
canonicity facts of the data fragment.

\begin{thm}[Closed readings and totality; classical, each conclusion a derivation in \rga]
\label{thm:tk-total}
For a closed element $c : A$ of $\Mpos$, \rga derives the one formula
$\per{A}(\Ccl{c}, \Ccl{c})$.  For $c : \NT$ this formula says that the
compiled code has a value: \rga derives $\exists v.\, \Val(\Ccl{c}, v)$.
For a closed $f : \NT \to \NT$ and every number $m$, \rga derives that
the code of $f$ applied to the numeral code of $m$ has a value.
\thmnames{\isn{gmk\_closed\_El}, \isn{gmk\_total\_N}, \isn{gmk\_total\_fun}}{Proof: Appendix~\ref{sec:app-codes:val}.}
\end{thm}

\noindent
Totality here is an existential that \rga derives, with no
numeral named.  At $\NT \to \NT$ the closed reading is a single
universal sentence of \rga about the function's code, quantified as
the product clause is: over pairs of arguments and a witness.
\Cref{thm:tk-totall} below derives from the closed reading the simpler
sentence at the diagonal, $\forall m.\, \per{\NT}(\cmapp{\Ccl{f}}{\hat
m}, \cmapp{\Ccl{f}}{\hat m})$.  The pointwise form of the theorem is
weaker than both sentences.  Each statement is one derivation per derivation of
the calculus, not a uniform theorem inside \rga.

\begin{thm}[The numeral value of the compiled code; classical]
\label{thm:tk-codeval}
For a closed element $c : \NT$ of $\Mpos$ there is exactly one number
$n$ such that \rga derives $\Val(\Ccl{c}, \num{n})$.  For a closed
$f : \NT \to \NT$ and every $m$ there is exactly one $n$ such that \rga
derives that the code of $f$ applied to the numeral code of $m$ has the
value $\num{n}$.
\isastmt{gmk-codeval-N}
\isalegend{\isn{JEl}~[]~$c$~\isn{gmlNat} is the judgment $c : \NT$ in the empty context, \isn{gmkC}~(\isn{gms\_erO}~$c$)~[] is the compiled code $\Ccl{c}$, \isn{cmVal} is $\Val$, and $\vdash$ is \rga's derivability.}
\thmnames{\isn{gmk\_codeval\_N}, \isn{gmk\_codeval\_fun}}{Proof: Appendix~\ref{sec:app-codes:val}.}
\end{thm}

\noindent
The compiled code thus has a unique numeral value under the machine,
each value fact a derivation in \rga.  The theorem is a corollary of
the totality statement at $\NT$ (\cref{thm:tk-total}) and \rga's
witness property: the numeral is extracted in HOL from the derived
existential by the witness property, and its uniqueness comes from
\rga's consistency.  Both are HOL theorems about \rga\ that rest on
\rga's soundness and on its completeness at closed sentences, for its
evaluation semantics~\cite{rga-paper}.  The test theory \isn{GMK\_CheckS}
pins the facts of its list that occur in the cone: exactly \rga's
soundness, consistency and witness theorems, the soundness and
completeness facts \isn{rga\_open\_iff} and \isn{rga\_complete\_open},
and the two canonicity facts of the data fragment.

The value is invariant under the calculus's equality: if $\Mpos$
derives $a = b : \NT$ for closed $a$ and $b$, the two codes have one
common value (\isn{gmk\_codeval\_N\_eq}), so by uniqueness the value is
a function of the equality class.  One direction of the link to the
calculus's numerals is mechanized.  The code of the numeral $\Sx^n 0$
has the value $n$, by the machine's laws (\isn{gmd\_num\_code}); and
when $\Mc$ derives $c = \Sx^n 0 : \NT$ for a closed $c$, the code of $c$ has the value
$n$ (\cref{thm:gmd-codeval}, proved through the host of
\cref{sec:rimp}).  Both value facts are derivations in \rga, and every
derivation of $\Mpos$ is one of $\Mc$.  The converse is not obtained:
no theorem says that $\Mpos$ derives $c = \Sx^n 0 : \NT$ when $n$ is
the value of the code of $c$.  A
canonicity theorem of this kind would need a relation that mentions
source terms together with codes; it is an open problem.  The term
model of \cref{sec:tcalc:tm} evaluates source terms to numerals, but
it states no relation between that evaluation and the value of the
compiled code.

The pointwise totality of \cref{thm:tk-total} at $\NT \to \NT$ is a
schema, one \rga derivation per number $m$.  \rga also derives the
sentence at the diagonal, the schema's universal closure, as one
sentence.

\begin{thm}[A quantified totality sentence in \rga; classical, the conclusion a derivation in \rga]
\label{thm:tk-totall}
For every closed element $f : \NT \to \NT$ of $\Mpos$, \rga derives
from no hypotheses the single sentence
\[
  \forall m.\; \per{\NT}\bigl(\cmapp{\Ccl{f}}{\hat m},\,
    \cmapp{\Ccl{f}}{\hat m}\bigr),
\]
where $\hat m$ is the numeral code of the bound number variable $m$:
at every number, the code of $f$ applied to that number's numeral code
has a value.
\thmnames{\isn{rga.gmk\_total\_fun\_all}}{Proof: Appendix~\ref{sec:app-codes:val}.}
\end{thm}

\noindent
$\Mpos$ forms $\NT \to \NT$, a product over the positive domain $\NT$,
and since motives are unrestricted it admits the recursor at the
motive $\NT \to \NT$.  The proof weakens the closed reading of $f$ to
the context with one number variable, eliminates the product at the
variable's numeral code, and introduces the universal by \rga's own
rule.  No rule is added to \rga: the steps beyond the closed reading
are rules of \rga\ and of the reading.  The test theory \isn{GRK\_TotCheck} checks at
build time that its proof contains the closed reading and \rga's
universal introduction at an open context, and none of \rga's
soundness, omega-soundness, consistency, witness and disjunction
theorems, none of the host facts of \cref{sec:rimp} of that kind, and
neither consistency theorem of the first two instances of the reading
at codes.

The sentence by itself says nothing about which function the code
computes, and no general faithfulness of the compiler is mechanized.
What is mechanized is the machine value at numerals: for every numeral
equation $f\,\num m = \num n : \NT$ that $\Mc$ derives, \rga\ derives
that the code of $f$ at $m$ has the value $\num n$
(\cref{thm:gmd-codeval}; its proof, unlike the totality proof, goes
through the soundness of the host of \cref{sec:rimp}).  The quantified
totality theorem does not extend from $\Mpos$ to $\Mc$
(\cref{thm:gmd-any}).

\begin{thm}[Consistency of the sub-calculus; classical]
\label{thm:tk-con}
$\Mpos$ derives no closed element of $\Fin{0}$ and does not derive
$0 = \Sx\,0 : \NT$.
\thmnames{\isn{gmk\_consistent}}{Proof: Appendix~\ref{sec:app-codes:val}.}
\end{thm}

\noindent
The proof refutes the readings of the two judgments in \rga and then uses \rga's
consistency, itself a HOL theorem proved from \rga's soundness for its
evaluation semantics; no derivation of the theorem in \rga is given.
The sub-calculus also
erases into the explicit transcription of Smith's rules (the
transcription with added premises of \cref{sec:tcalc:smith}), by
\cref{thm:tc-smith} composed with the inclusion into $\Mc$
(\isn{gmk\_smith}); nothing about codes is added.

\paragraph{Controls.}  The reading discriminates, and the guard bites.

\begin{thm}[No closed element of $(\NT \to \NT) \to \NT$ in $\Mpos$; classical]
\label{thm:tk-nonpos}
$\Mpos$ derives no closed element of $(\NT \to \NT) \to \NT$, by any
rule, conversion, $\eta$ and the eliminators included.
\thmnames{\isn{gpg\_ctl\_no\_el\_nonpos}}{Proof: Appendix~\ref{sec:app-codes:front}.}
\end{thm}

\noindent
The proof goes through the reading: soundness gives genericity, which
carries the guard at every product domain hereditarily.  The full
calculus $\Mc$ derives such an element
(\isn{gpg\_ctl\_full\_el\_nonpos}), and no dependent sum with such a
product as its second component is a type of $\Mpos$
(\isn{gpg\_ctl\_no\_el\_nonpos\_cod}).  A context holding a function
variable $f : \NT \to \NT$ is valid for $\Mpos$; a context holding a
functional of type $(\NT \to \NT) \to \NT$ is not
(\isn{gpg\_ctl\_vctx\_fun}, \isn{gpg\_ctl\_vctx\_functional\_not}).
These facts show that the guard is effective.  They do not show that
the guard is necessary for a sound reading in \rga: that the reading by
implication fails at products over $\NT \to \NT$ in every
proof-grounded host is a prediction (\cref{sec:pgfront}).  In the host
of \cref{sec:rimp} there is no guard, but there the product clause is
read by a rule-implication, not by \rga's implication, so that reading
neither confirms nor refutes the prediction.

So the scope of the first instance is this: no $\lambda$ over a
variable of function type, and no product over a sum or dependent sum
with a function component; function variables are allowed in
contexts, and codomains and motives are not restricted.

\subsection{Instance 2: hosts with arithmetic totality}
\label{sec:tcodes:ati}

The second instance takes the trivial guard in a host with arithmetic
totality, the rule \ati of \oga~\cite{oga-paper}: if the system
derives that every instance of a universal is decided, the universal
is decided.

\begin{defi}[The second host locale]
\label{thm:tk-gmahost}
A host with arithmetic totality is a calculus with \rga's rules that
admits discarding ill-formed hypotheses and has \ati.
\thmnames{\isn{gma\_host}}{Discussed in Appendix~\ref{sec:app-codes:guards}.}
\end{defi}

\begin{thm}[Every relation instance is decided; classical]
\label{thm:tk-perB}
In a host with arithmetic totality, every relation instance at
numeral-typed codes and environment is derivably decided, and the
trivial guard meets the host locale.
\thmnames{\isn{gma\_per\_B}, \isn{gma\_host\_top}}{Proof: Appendix~\ref{sec:app-codes:guards}.}
\end{thm}

\noindent
That every relation instance is derivably decided does not mean that
any instance is derivable.  The reading does not become trivial under
\ati: the instance of part~3 of \cref{thm:tk-ex} is decided, and no
omega-sound host with \ati\ derives it.

\begin{thm}[Soundness of the universe-free calculus; classical, each instance a derivation in the host]
\label{thm:tk-soundT}
In every host with arithmetic totality, every judgment derivable in
$\Mc$ over a context valid in $\Mc$ holds in the reading.
\isastmt{gma-soundT}
\isalegend{a fact of the locale of a host with arithmetic totality, shown without the locale's assumptions: \isn{gml\_der} is $\Mc$, the second hypothesis says that the context of $J$ is valid in $\Mc$, and \isn{gmk\_holds}~$J$ says that $J$ holds in the reading in the host.}
\thmnames{\isn{gma\_soundT}}{Proof: Appendices~\ref{sec:app-codes:generic} and~\ref{sec:app-codes:guards}.}
\end{thm}

\noindent
This covers products over every domain, $\Sigma$, $+$, the finite
types, $\NT$ and extensional identity; there is no universe.  The
context hypothesis is the validity of \cref{sec:tcalc:syntax}, weaker
than that of the first instance, and it admits contexts holding
functionals.  The theorem is a HOL schema.  The test theory
\isn{GMA\_Check} checks that its cone contains \ati\ (\isn{ir\_allTI}
and its open form) and none of a list of excluded facts:
omega-soundness (\isn{omega\_sound}, \isn{omega\_sound0},
\isn{rga\_omega\_sound}), consistency, \rga's witness theorem,
closed-value theorem and soundness, the omega assumption of
\cref{thm:tk-om}, ground induction, the bivalence rules and the
canonicity facts of the data fragment.  As in the first instance, closed readings
are single host derivations (\isn{gma\_closed\_El}), and totality at
$\NT$ is a host existential with no numeral named.

\begin{thm}[Totality at $\NT$; classical, the conclusion a derivation in the host]
\label{thm:tk-totalT}
For a closed element $c : \NT$ of $\Mc$, every host with arithmetic
totality derives that $\Ccl{c}$ has a value.
\thmnames{\isn{gma\_total\_N}}{Proof: Appendix~\ref{sec:app-codes:val}.}
\end{thm}

\paragraph{Omega-sound hosts.}  The value theorems use more than \ati.  A host is
\emph{omega-sound} when every sentence that it derives at the empty
context is true in \rga's omega model $\Mw$, the standard reading of
\rga's sentences over the numbers~\cite{rga-paper}.

\begin{defi}[The omega assumption]
\label{thm:tk-om}
An omega-sound host with arithmetic totality is a host with
arithmetic totality whose every derivation at the empty context
concludes a sentence true in $\Mw$.
\thmnames{\isn{gma\_omhost\_axioms}, \isn{gma\_om}}{Discussed in Appendix~\ref{sec:app-codes:val}.}
\end{defi}

\noindent
\oga is the one instance in the development: its omega-soundness at
the empty context is a HOL theorem~\cite{oga-paper}
(\isn{omega\_sound0}).  So ``in every omega-sound host with \ati''
means, concretely, in \oga.

\begin{thm}[Unique numeral values; classical]
\label{thm:tk-codevalT}
In an omega-sound host with arithmetic totality: if the host derives
at the empty context that a code is a number and that the code has the
numeral values $\num{n}$ and $\num{n'}$, then $n = n'$; for a
closed element $c : \NT$ of $\Mc$ there is exactly one $n$ such that
the host derives $\Val(\Ccl{c}, \num{n})$; and the same holds for the
code of a closed $f : \NT \to \NT$ applied to the numeral code of each
$m$.
\thmnames{\isn{gma\_val\_unique}, \isn{gma\_codeval\_N}, \isn{gma\_codeval\_fun}}{Proof: Appendix~\ref{sec:app-codes:val}.}
\end{thm}

\noindent
The compiled code of a closed element of $\NT$ has a unique numeral
value under the machine, and, as in the first instance, the value is
invariant under the calculus's equality (\isn{gma\_codeval\_N\_eq}).
The route differs from the first instance's, because \oga has no
witness property.

\begin{thm}[\oga has no witness property; classical]
\label{thm:tk-nowit}
\oga derives an existential sentence none of whose numeral instances
it derives.
\thmnames{\isn{oga\_no\_witness\_property}}{}
\end{thm}

\noindent
The value is found from truth instead.  The host derives that the code
has a value, so by the host's omega-soundness the existential is true,
and the omega model supplies the numeral and the step count.  \rga's
\emph{closed-value theorem} (\isn{closed\_val}) says that if \rga\
derives that a closed expression is a number, then it derives that the
expression equals some numeral; it rests on \rga's soundness and
completeness at closed values for its evaluation semantics.  By \rga's
omega-soundness and the closed-value theorem, the true value statement
is a derivation in \rga, and the host contains \rga.  Uniqueness is
the host's omega-soundness again.  No witness theorem enters: the test
theory \isn{GMA\_Check} checks that \rga's witness theorem,
consistency and soundness theorems are absent from the cone and pins
the listed facts that are present.  So \cref{thm:tk-codevalT} rests on three
HOL facts: the host's omega-soundness, \rga's omega-soundness, and
\rga's closed-value theorem.

\begin{thm}[Consistency of the universe-free calculus; classical]
\label{thm:tk-conT}
If some omega-sound host with arithmetic totality exists (for
instance \oga), then $\Mc$ derives no closed element of $\Fin{0}$ and
does not derive $0 = \Sx\,0 : \NT$.
\thmnames{\isn{gma\_consistent}}{Proof: Appendix~\ref{sec:app-codes:val}.}
\end{thm}

\noindent
The theorem is stated inside the locale of such hosts.  \oga\ is one,
so the conclusion holds outright.  The instance at \oga
rests on \oga's omega-soundness, which is stronger than \oga's
consistency: the consistency of \oga alone is not shown to suffice.
\Cref{tab:routes} lists the other routes to this
proposition; the one through the host of \cref{sec:rimp}
(\cref{thm:grk-con}) is free of omega-soundness and of \ati.

The value of the compiled code is also a derivation in \rga, not only
in the host.

\begin{thm}[Unique numeral values of the compiled code, derived in \rga; classical, each value statement a derivation in \rga]
\label{thm:tk-codeval-rga}
If an omega-sound host with arithmetic totality exists (for instance
\oga), then for every closed element $c : \NT$ of $\Mc$ there is
exactly one $n$ such that \rga derives $\Val(\Ccl{c}, \num{n})$, and
likewise for the code of a closed $f : \NT \to \NT$ applied to the
numeral code of each $m$.
\thmnames{\isn{gpg\_codeval\_N\_rga}, \isn{gpg\_codeval\_fun\_rga}}{Proof: Appendix~\ref{sec:app-codes:val}.}
\end{thm}

\noindent
The proof passes through the host in three steps.  The host derives
that the compiled code has a value, an existential sentence, using its
arithmetic totality.  The host's omega-soundness makes that sentence
true.  \rga's omega-soundness and its closed-value theorem then give
the true value statement as a derivation in \rga.  So the conclusion
is about \rga, while the warrant includes the host's: the theorem is a
termination statement for the compiled code, with its value derived in
\rga.  \oga\ is such a host, so the conclusion holds outright; the
instance at \oga is \isn{gpg\_codeval\_N\_oga}.
The statement as a whole is a HOL fact: \rga derives each value
statement, and no derivation of the whole in \rga is given.  The same
proposition has a second proof, free of omega-soundness and of \ati,
through the host of \cref{sec:rimp} (\cref{thm:grk-codeval-rga}).
Neither proof is a reading of $\Mc$ in \rga.

\paragraph{Examples.}  Three closed derivations of $\Mc$ beyond the
first instance show the second instance at work.

\begin{thm}[Examples; classical]
\label{thm:tk-ex}
\begin{enumerate}
\item The object $\lambda f.\, f\,0$ is a closed element of
  $(\NT \to \NT) \to \NT$, and the code of its application to the
  successor function $\lambda x.\,\Sx\,x$ has the numeral value $1$ in
  every omega-sound host with arithmetic totality.
\item The recursor at the function-valued motive $\NT \to \NT$,
  $R = \recN(\lambda y.\, y,\ \lambda n\,h.\,\lambda y.\,\Sx(h\,y),\ 1)$,
  is a closed element of $\NT \to \NT$, and the code of $R\,1$ has the
  numeral value $2$ in every omega-sound host with arithmetic totality,
  in particular in \oga.
\item No omega-sound host with arithmetic totality derives the
  relation instance of $(\NT \to \NT) \to \NT$ at the codes of
  $\lambda f.\, f\,0$ and $\lambda f.\, f\,1$.
\end{enumerate}
\thmnames{\isn{gma\_ex\_app\_one}, \isn{gpg\_ctl\_T\_codeval}, \isn{gpg\_ctl\_refute\_PiF}; also \isn{gpg\_ctl\_T\_codeval\_oga}}{}
\end{thm}

\noindent
In the first two examples the value stated in the theorem agrees with a
computation of the machine run directly in \rga, which uses none of
the readings (\isn{gma\_ex\_app\_val}, \isn{gpg\_ctl\_T\_val}); in the
first the computation is the application of the compiled codes, not a
reduction of $(\lambda f.\, f\,0)(\lambda x.\,\Sx\,x)$.  In the third
example, applied to the code of the successor function, which the
reading relates to itself, the two codes have the values $1$ and $2$;
the relation at $\NT$ asks for one common value, so a derived relation
instance would contradict the uniqueness of values.
So the reading discriminates at a product over a domain that is not
positive.  A wrong closed equation, $R\,1 = 1 : \NT$, is not derivable
in $\Mc$ if an omega-sound host with arithmetic totality exists
(\isn{gpg\_ctl\_T\_wrong}), and so, with \oga\ as the host, not
derivable (\isn{gpg\_ctl\_T\_wrong\_oga}); and the open judgment
$f : (\NT \to \NT) \to \NT \vdash f\,(\lambda y.\,y) : \NT$, over a
context that the first instance does not admit, is read at a closing
(\isn{gpg\_ctl\_open\_read}).

\subsection{Limits}
\label{sec:tcodes:limits}

Four limits apply to all three instances (\cref{sec:rimp:limits}
lists the third instance's own limits).
\begin{itemize}
\item There is no universe at codes.  The failing obligation is
  Smith's rule for the code of a product, whose reading needs
  implication introduction at the truth atom of an open code.  That
  this amounts to the bivalence of \iga's truth term is argued, not
  mechanized; \iga\ extended by that bivalence rule is not
  omega-sound (\isn{up\_itb\_not\_omega\_sound};
  classical~\cite{iga-paper}).  Whether some other construction gives
  a universe at codes in a proof-grounded host is open.  For the host of \cref{sec:rimp} no
  construction of a universe is proposed and no failing obligation is
  identified.
\item Identity is extensional, and the reading carries no information
  about identity proofs.
\item No theorem derives one instance of the reading from another.
  The three instances use the
  same relation formulas, with the former as a parameter
  (\cref{thm:tk-rimhost}), and for \oga the sub-calculus is covered
  directly by \cref{thm:tk-soundT}; but the hosts, guards and formers
  differ.  Two consequences of the third instance are
  the same propositions as consequences of the second
  (\cref{thm:grk-codeval-rga,thm:grk-con}), with different proofs.
\item Context validity is a hypothesis of every open-judgment result.
  It is not shown to be necessary.
\end{itemize}

\providecommand{\rkF}[3]{F_{#1}(#2;\,#3)}	%
\providecommand{\rkante}{\mathrm{ante}}	%
\providecommand{\rkar}{\mathrm{ar}}	%
\providecommand{\rklv}{\mathrm{lv}}	%
\providecommand{\rksv}{\mathrm{sv}}	%
\providecommand{\rkEs}{\mathcal{E}}	%
\providecommand{\dgT}{\mathsf{d}}	%
\providecommand{\dgF}{\delta}	%
\providecommand{\Tot}[1]{\mathrm{Tot}(#1)}	%

\section{The Strict Rule-Implication}
\label{sec:rimp}

This section adds one package of rules to \rga, the strict
rule-implication.  At one table the extended host
reads the whole universe-free calculus $\Mc$ (\cref{thm:grk-read}), and
at that table it derives a sentence of \rga's language that \rga\ does
not derive (\cref{thm:gmd-nottot}).  The host is consistent with
no hypothesis: at every table it is sound and complete for an extended
certificate evaluation (\cref{thm:sri-sound,thm:sri-true}), and at
every table computable on codes it is proof-grounded
(\cref{thm:sri-pgh}).

The reading of \cref{sec:tcodes} uses, at every product, an
introduction rule for the product clause's conditional, discharging
the clause's hypothesis.  \rga's
implication has one only at a decided hypothesis, so the first
instance restricts product domains to positive types, where the
hypothesis is decided by \rga's rules, and the second adds \ati, which
decides every hypothesis the reading meets.  Dropping the side condition outright is
excluded by Curry's paradox (\cref{thm:pf-curry}).  This section adds
to \rga\ a package of a different kind: a new family of formulas,
\emph{rule-implications}, each with an introduction rule whose side
conditions are of another sort.  The rule asks the objects the
formula speaks about to be numbers, and a condition on the table of
constants limits which rule-implications the formula's hypothesis may
mention; the rule does not ask the hypothesis to be decided.  The package is \emph{the strict
rule-implication}, \sri.  ``Strict'' is meant as in strict evaluation:
the introduction rule asks every slot (every object the formula
speaks about) to be derivably a number, and a rule-implication is
true only when every slot has a numeral
value.  The implication of \cref{thm:pf-curry}, whose
introduction rule asks nothing of the hypothesis but well-formedness
and which Curry's argument makes inconsistent over \rga, is called \emph{the unrestricted
rule-implication} throughout the paper.

\paragraph{What the section shows.}  The host $\rgaRI$ is \rga\
extended by the package at a table $T$ of constants, with exactly the
rules of \rga\ and of \sri at $T$ (\cref{sec:rimp:pkg}).  At one concrete
table, the \emph{type-layer table}, the full universe-free calculus $\Mc$ is read
in the host with no guard on product domains and no totality rule
(\cref{sec:rimp:read}), and the compiled code of every closed element
of $\NT$ has a unique numeral value (\cref{sec:rimp:val}).
At that table the host is not conservative over \rga: it derives the
totality sentence of the compiled code of one element of $\NT \to \NT$
of $\Mc$, a sentence of \rga's language that \rga\ does not derive
(\cref{sec:rimp:price}, \cref{thm:gmd-nottot}).  Three results on
computability hold for $\rgaRI$ (\cref{sec:rimp:comp}).  At every
table computable on codes, the type-layer table among them, the host's derivability is
recursively enumerable, in the mechanized sense that
\cref{sec:rimp:comp} recalls.  At
every table, the set of numbers whose decoding it derives from no
hypotheses is not recursive.  And one halting instance is left
undecided at all tables without self-mention, the tables in which an
antecedent mentions constants of lower rank only; at each of them the
totality induction rule of \ati\ is not admissible.  A theorem about
\rga\ alone stands beside
these: any set of sentences of \rga's language that contains every
sentence \rga derives and no sentence together with its negation has a
non-recursive set of codes (\cref{thm:rga-rosser}), and its instance at
the hosts proves their non-recursiveness a second time, for the set of
codes of their theorems (\cref{thm:sri-rosser}).

The rest is the background that the companion paper also has: the
package, the evaluation, soundness with its consequences,
enumerability and the gap.  Every table of this paper is a table
without self-mention (\cref{thm:sri-tab-lv}), at the order of the
natural numbers; \cref{sec:rimp:pkg} states the general condition on
tables.

\paragraph{This section and the companion paper.}  The package is also
the subject of a companion paper~\cite{siga-paper}, which develops its
general theory: order packages with an accessibility condition, tables
whose constants mention themselves below a guard, hosts with \iga's
fixed-point rule, bounds, and second incompleteness for those hosts.
The two papers rest on one mechanization of the host, the session
\isn{RGA\_SRI}.  The mechanized host has a parameter for further rules, the
\emph{extra step}, and its soundness locale is stated for every extra
step that preserves the invariant of the soundness proof
(\cref{thm:sri-sound}).  The soundness, completeness and consistency
theorems below are facts of the mechanization's locales, which this
section applies at the host with no extra step, $\rgaRI$; the
companion paper applies them at its host with the fixed-point rule.
This section states the package at the order of the natural numbers
(the numeral order of \cref{sec:rimp:pkg}) and, apart from
the soundness theorem and the theorems stated for every sound host,
with no extra step.  It is self-contained.  Where the companion paper has a theorem of this
section too, the theorem's names line names the counterpart
there.\footnote{The two papers differ in some words.  In the companion
  paper ``the host'' is the host with the fixed-point rule; a
  ``level'' is the value of the level slot, this paper's slot level,
  where a level here is the pair of a rank and a slot level; ``the
  guard condition'' is this paper's table condition; a
  rule-implication's ``consequent'' is its body; an ``extra rule'' is
  the extra step; and the ``read-back property'' is the internalized
  entailment of \cref{thm:sri-ri}.}  This paper's own part is the
type-layer table and what follows from it
(\cref{sec:rimp:read,sec:rimp:val,sec:rimp:price}); the host's
certificate interface, a set of conditions from the coinduction paper
(\cref{thm:sri-pg}); the agreement of the levels with the ranks at
tables without self-mention (\cref{thm:sri-compat}); and, in
\cref{sec:rimp:comp}, the universal table's simulation, the uniformity
theorem and non-recursiveness.  The enumerability and gap theorems of
\cref{sec:rimp:comp} are the forms with no extra step of results that
the companion paper states at the fixed-point rule.

Every theorem of this section is a HOL theorem, a classical fact about
the host; where a statement is a derivation in a system, the system is
named.  \Cref{sec:rimp:limits} lists what is not proved about this
host.  The proofs are in Appendix~\ref{sec:app-rimp}, and each theorem
names the subsection that holds its proof, except the theorems of
\cref{sec:rimp:price}, whose proofs are sketched in the text only.
Appendix~\ref{sec:app-rimp:param} has the parameters of the mechanized
statements that this paper does not use (the general order package,
side premises of the introduction rule) and a key to the generated
Isabelle statements of \cref{sec:rimp:pkg}.

\subsection{The package}
\label{sec:rimp:pkg}

This subsection gives the package in the order of its use: the
formulas, the two rules with an example, and then the condition on
tables, first in the simple form that every table of this paper meets
and then in general.

\paragraph{Rule-implications.}  A \emph{table} names a set $\rkEs$ of new
constants.  Each constant $k$ has an \emph{arity} $\rkar(k)$, a
\emph{rank} $\rklv(k)$, which is a natural number (written $\rklv$
after its Isabelle name), and an
\emph{antecedent} $\rkante_k$, a function (in HOL) from lists of
$\rkar(k)$ expressions to an expression.  The arguments of $k$ are its
\emph{slots}, and the first slot of a constant of positive arity is its
\emph{level slot} (slot~$0$ in the Isabelle sources).  For slots $\vec t = t_1, \dots, t_n$ with $n = \rkar(k)$
and an expression $b$, the \emph{rule-implication}
\[
  \rkF{k}{\vec t}{b} \;=\; k \cdot t_1 \cdots t_n \cdot b
\]
is the constant applied to its slots and then to the \emph{body} $b$.
Informally, $\rkF{k}{\vec t}{b}$ says: for the objects $\vec t$, the
body $b$ follows from the antecedent $\rkante_k(\vec t)$.  The
antecedent is not written in the formula; the table computes it from
the slots.  The new constants extend
\rga's signature (\cref{sec:base:gcalc}) as nullary operators with no
head steps of their own; an expression is well formed at the extended
signature when it is built from \rga's constructors and the constants
of $\rkEs$.
The data $\rkEs$, $\rkar$, $\rklv$ and $\rkante$ are a \emph{table}
when they meet the conditions of \cref{def:sri-tab} below; the rules
come first.

\paragraph{The host.}  The host is a step relation on proof lists.  A
step is one of: a step of \rga; one of the twelve rules of \rga\ whose
side conditions mention well-formedness or head steps, restated at the
extended signature; number induction at every body of the extended
signature; or one of the two new rules below.  The Isabelle locale
\isn{sri\_host} carries one more parameter, an \emph{extra step}: a
further rule, constrained only by monotonicity and preservation of
well-formedness, so that the soundness theorem can serve other bases.
$\rgaRI$ denotes the host at the table $T$ with no extra step
(\isn{sri\_noX}, the empty rule).  Each theorem below names the tables
at which it holds: every table, unless it says ``without
self-mention'' or ``computable on codes'', or names one table.

\begin{thm}[The two rules; classical, each conclusion a derivation in the host]
\label{thm:sri-rules}
Let $k \in \rkEs$ and let $\vec t$ have length $\rkar(k)$.
\begin{itemize}
\item \emph{Introduction, with strict slots.}  If $\Gamma \vdash
  t_i\,\jnat$ for every slot and $\rkante_k(\vec t), \Gamma \vdash
  b$, then $\Gamma \vdash \rkF{k}{\vec t}{b}$.
\item \emph{Elimination (modus ponens).}  If $\Gamma \vdash
  \rkF{k}{\vec t}{b}$ and $\Gamma \vdash \rkante_k(\vec t)$, then
  $\Gamma \vdash b$.
\end{itemize}
\isastmt{sri-ir-I}
\isastmt{sri-ir-E}
\isalegend{$E$, \isn{ar} and \isn{ante} are the table's constants, arity and antecedent; \isn{sri\_F}~$k$~$\mathit{ts}$~$b$ is $\rkF{k}{\vec t}{b}$; $t\,\mathbf{N}$ is $t\,\jnat$; $a \triangleright \Gamma$ is the context $\Gamma$ with the hypothesis $a$ added; and $\vdash$ is the host's derivability.}
\thmnames{\isn{sri\_ir\_I}, \isn{sri\_ir\_E}}{Proof: Appendix~\ref{sec:app-rimp:host}.  The companion paper takes the two rules as its host's defining rules~\cite[subsection ``The rule-implication and its two rules'']{siga-paper}.}
\end{thm}

\noindent
Neither rule asks the antecedent to be decided.  The introduction
rule asks instead that the slots be numbers, which is the \emph{habeas
quid} discipline of \cref{sec:base:rga} applied to the objects the
formula is about.  Compared with \rga's implication, whose deduction
theorem asks for a decided hypothesis, the rule-implication trades
decidedness of the hypothesis for two other restrictions: numbers in
the slots, and the table condition.  Compared with the
unrestricted rule-implication of \cref{thm:pf-curry}, which
derives $0 = 1$, it adds the same two restrictions; the controls below
show, for each, a derivation of $0 = 1$ that it blocks.

Two small tables make the definition concrete.  At the table with one
constant $10$ of arity $1$ and rank $0$ whose antecedent at a slot
$t$ is $t = 0$, the rule-implication $\rkF{10}{0}{0 = 0}$ (``for $0$,
from $0 = 0$ infer $0 = 0$'') is derivable and true, and
$\rkF{10}{0}{0 = 1}$ is not derivable (\isn{sri\_tiny\_true\_iff},
\isn{sri\_tiny\_bad\_not\_derivable}).  At a table with two ranks, the
antecedent of a rank-$1$ constant at the slot $t$ is the rank-$0$
rule-implication at the same slot, and the rank-$1$ rule-implications
are derived and evaluated through the rank below
(\isn{sri\_host\_two}, \isn{sri\_two\_F\_derivable},
\isn{sri\_two\_ante\_L}).

\paragraph{Why tables carry a condition.}  Not every choice of
antecedents gives a consistent host.  At one constant whose antecedent
is the constant's own rule-implication at the same slot, with the
body $0 = 1$, the two rules
derive $0 = 1$ in five judgments (\cref{thm:sri-bad}).  The boxed
overview of \cref{sec:rimp:eval} explains the condition from the side
of the evaluation: the evaluation reads an antecedent's truth from
below, and the table condition is what makes that reading agree with
the antecedent's truth.  So a table limits which constants an
antecedent may mention.

\begin{defi}[Tables]
\label{def:sri-tab}
A table is a constant set $\rkEs$ with functions $\rkar$, $\rklv$ and
$\rkante$ that meet four conditions.  The first three are stated for
every $k \in \rkEs$ and every slot list $\vec t$ of length $\rkar(k)$,
and the fourth for every $k \in \rkEs$ and every list $\vec n$ of
$\rkar(k)$ numbers:
\begin{enumerate}
\item every constant's code is at least $10$, so it is none of \rga's
  operators;
\item the antecedent commutes with substitution:
  $\sigma(\rkante_k(\vec t)) = \rkante_k(\sigma(\vec t))$;
\item the antecedent of well-formed slots is well formed at the
  extended signature;
\item \emph{the table condition}: the antecedent at numeral slots,
  $\rkante_k(\tofn{\vec n})$, is \emph{guarded} for the rank $\rklv(k)$
  and the \emph{slot level} $\rksv(k, \vec n)$, which is the value $n_1$
  of the level slot, or $0$ when $k$ has no slot.  Guardedness is the
  judgment of the \emph{guard discipline}, described
  below and defined in \cref{defi:app-rimp:gd}.
\end{enumerate}
\thmnames{\isn{sri\_tab}; the slot level \isn{sri\_sv}; the guard discipline \isn{sri\_gd}}{In full in Appendix~\ref{sec:app-rimp:host}.  The companion paper's definition~\cite[definition ``Table'']{siga-paper} is this predicate at any order package, with an accessibility condition, which holds at the numeral order (\cref{thm:sri-ord}).}
\end{defi}

\noindent
The table condition is a condition on the table, not a premise of a
rule.  It is stated at numeral slots because the evaluation reads an
antecedent only there.

\paragraph{One parameter: the comparison.}  The mechanization states
the table condition, and every fact that depends on it, for a
comparison that is a parameter of the table, an \emph{order package};
a package is \emph{valued} when its comparison, applied to numerals,
evaluates to the truth value of the relation that it is read as, a
relation with the order properties that \cref{def:sri-ord} lists.
This paper uses one package throughout, the \emph{numeral order}, the
order $<$ of the natural numbers, which is valued.  From here on,
\emph{table}, \emph{guarded} and \emph{level} are meant at the numeral
order, ``at every table'' means at every table at the numeral order,
and $\rgaRI$ is the system at such a table $T$.  Some theorems below
are stated for every package, or for every valued package, as the
mechanization states them; the paper uses their instances at the
numeral order only.  Appendix~\ref{sec:app-rimp:param} states the general package
(\cref{def:sri-ord}), with the formal host's parameter for side
premises of the introduction rule (empty in this paper) and the valued
host \isn{sri\_hostv}, in which some facts below are stated.

\begin{thm}[The table predicate at the numeral order; classical]
\label{thm:sri-tab}
In every host, at any order package, the antecedent at numeral slots
is guarded for the constant's rank and the slot level: the fourth
condition of \cref{def:sri-tab}, in the form in which the host's facts
use it.  Data that meet the four conditions of \cref{def:sri-tab}
satisfy the mechanized predicate \isn{sri\_tab} at the numeral order.
\thmnames{\isn{sri\_tab\_numI}, \isn{sri\_ante\_gd}}{In full in Appendix~\ref{sec:app-rimp:host}.  The second statement is an instance of the companion paper's definition at its numeral package~\cite[definition ``Table'']{siga-paper}.}
\end{thm}

\paragraph{Tables without self-mention.}  The simplest way to meet the
table condition is to mention no constant of the same or a higher rank
at all: whenever every constant of $\rkEs$ that occurs in the slots
$\vec t$ has rank below $\rklv(k)$, so does every constant of $\rkEs$
that occurs in $\rkante_k(\vec t)$.  A table with this property is a
\emph{table without self-mention} (\isn{sri\_tab\_lv}).  The property
excludes a constant whose antecedent contains the constant itself,
directly or through a recursor branch, and a pair of constants whose
antecedents mention each other; the table condition excludes these only
when the mention is unguarded.

\begin{thm}[Tables without self-mention; classical]
\label{thm:sri-tab-lv}
Data that meet the first three conditions of \cref{def:sri-tab} and the
property above are a table, and a table without self-mention.  The
property mentions no comparison, and the mechanized statement gives a
table at every order package whose comparisons are closed and well
formed; so a table without
self-mention at one such package is one at every such package, the
numeral order among them.  At a
table without self-mention the level table of \cref{sec:rimp:eval}
agrees with the one defined by recursion on the rank alone, and the two
evaluations coincide (\cref{thm:sri-compat}).
\thmnames{\isn{sri\_tab\_scanI}, \isn{sri\_tab\_lvI}}{Proof: Appendix~\ref{sec:app-rimp:host}.  The first fact is also in the companion paper~\cite[proposition ``The obligation for a table without self-mention'']{siga-paper}.}
\end{thm}

\noindent
Every table this paper uses meets the property: the empty table, the
one-constant and two-rank example tables above (through
\isn{sri\_host\_scanI}, the host's form of \isn{sri\_tab\_scanI}), the
type-layer table of \cref{sec:rimp:read}
and the universal table of \cref{sec:rimp:comp} (\isn{grk\_tab\_lv},
\isn{rku\_tab\_lv}; the mechanized statements for these two tables carry
the premise \isn{sri\_ord}~\isn{sR} and hold at every such package, by
\cref{thm:sri-tab-lv}).

\paragraph{The table condition in general: the guard discipline.}  Every
table of this paper is a table without self-mention, so the general
form of the table condition is used below only through the theorems
that are stated for every table.  A \emph{node} is a
constant $k$ together with numeral values $\vec n$ for its slots.  The
\emph{level} of a node is the pair $(\rklv(k), \rksv(k, \vec n))$ of its
rank and its slot level, and levels are ordered with the rank first:
$(r, \beta)$ is below $(r', \beta')$ when $r < r'$, or $r = r'$ and
$\beta < \beta'$.  In this section a \emph{level} is this pair, a
stratum of the host's evaluation.  The level slot and its value, the
slot level (both defined above), and the level parameter and the level
table of \cref{sec:rimp:eval} are named for their role in that
evaluation; none of them is a level.  The levels of the set calculus
(\cref{sec:univ}) and the index of a type universe
(\cref{sec:tsets:tower}) are other notions.  The guard discipline says which constants the
antecedent of a node of level $(r, \beta)$ may contain, and where.
\begin{itemize}
\item A constant of rank below $r$ may occur anywhere.
\item A constant of rank $r$ and positive arity, the node's own
  constant among them, may occur only applied to a first argument that
  is \emph{low}: a numeral below $\beta$, or a variable \emph{marked} as
  standing for a number below $\beta$.  So a node that such a mention
  grows into, once its remaining slots are filled, has a level below
  $(r, \beta)$.
\item A variable is marked only by a decided test.  It must be bound by
  a universal quantifier of the antecedent, and the mark holds in the
  right disjunct of a \emph{guard}: a disjunction $\neg(v < \tofn\beta)
  \lor \varphi$, where $<$ is \rga's decided comparison of numbers and
  $\tofn\beta$ is the numeral of the node's slot level, or a disjunction
  $\neg(v = a) \lor \varphi$ with $a$ low.  In both, $\varphi$ is read
  only when $v$ is below $\beta$.  Here and in the example below, $a <
  b$ stands for the application $R_< \cdot a \cdot b$ of one closed
  expression of \rga, the comparison $R_< = \lambda x.\,\lambda y.\
  (\Sx\,x \mathbin{\dot-} y = 0)$ with $\dot-$ the truncated
  subtraction (\isn{sri\_ltR}); the judgment recognizes exactly this
  application.
\item No other occurrence of a constant of rank $r$ or above is
  admitted, with one exception that arises when the evaluation
  instantiates a guarded universal at a numeral: at a guard whose left
  disjunct is then true outright or by a mark, nothing is asked of the
  right disjunct (clauses (7), (9) and~(10) of
  \cref{defi:app-rimp:gd}).
\end{itemize}
In short, a constant may mention constants of lower rank without
restriction, and may mention constants of its own rank, itself among
them, only below a decided bound on its level slot.  For example, let $c$ have two slots and the antecedent
\[
  \rkante_c(t_1, t_2) \;=\; \mathbf A \cdot \lambda v.\ \bigl(\neg(v <
  t_1) \lor \rkF{c}{v, t_2}{t_2 = 0}\bigr),
\]
which says that for every $v$ below $t_1$ the rule-implication of $c$
at $v$ and $t_2$, with the body $t_2 = 0$, holds.  At numeral slots
$\tofn\beta, \tofn m$ the node has slot level $\beta$; the universal
binds $v$, the guard $\neg(v < \tofn\beta) \lor \cdots$ marks $v$, and
$c$ occurs only applied to the marked $v$.  So this antecedent is
guarded for the level $(\rklv(c), \beta)$, whatever the rank of $c$,
although it mentions $c$: it speaks of $c$ only at the levels
$(\rklv(c), v)$ with $v < \beta$.  The example is an illustration read
off the clauses of \cref{defi:app-rimp:gd}, not a mechanized instance,
and it is not one of this paper's tables.  The judgment has ten
clauses, six for the shapes above and four that close it under the
numeral instances that the evaluation forms
(Appendix~\ref{sec:app-rimp:host}).

The tables with guarded self-mention are what a
hierarchy indexed by a slot uses: a family of rule-implications whose member at an index
speaks of the members at smaller indices is one constant whose level
slot carries the index, as in the example.  This paper proves the
host's general theory for this wider class and claims no result about a
particular table with self-mention.

\begin{thm}[The empty table is \rga; classical]
\label{thm:sri-empty}
At the empty table with no extra step, for every arity, rank and
antecedent function, the host's step relation is \rga's, its
entailment is \rga's, its evaluation (\cref{sec:rimp:eval}) is \rga's
certificate evaluation at every level parameter, and no head of the
evaluation is a new constant.
\thmnames{\isn{sri\_empty\_eq}}{Proof: Appendix~\ref{sec:app-rimp:cons}.  The companion paper's analog is for its host with the fixed-point rule~\cite[theorem ``The empty table is \iga'']{siga-paper}.}
\end{thm}

\noindent
So the package changes nothing until a table names constants.  A
nonempty table can add theorems in \rga's own language: the host at the
type-layer table is not conservative over \rga\
(\cref{thm:gmd-nottot}).

\paragraph{Tables computable on codes.}  Some theorems below, the
first of them \cref{thm:sri-pgh}, are stated at the tables computable
on codes.  At such a table, membership in the constant set is
primitive recursive, and the arity and the antecedent agree on their
domain with primitive recursive functions on codes.  The
definition is \cref{thm:sri-tabre}, stated with the enumerability
theorem that uses it, and the type-layer table is such a table
(\cref{thm:grk-re}).

\subsection{The extended certificate evaluation}
\label{sec:rimp:eval}

The certificate evaluation of $\rgaRI$ extends \rga's by a clause for
the rule-implication, and completeness holds because a true formula
is, by the definition of the evaluation, witnessed by host derivations.

\paragraph{\rga's certificate evaluation.}  The semantics for which
\rga\ is proof-grounded (\cref{sec:base:cat}) is a pair of inductive
relations, a head judgment and a value judgment, indexed by a step
count~$s$.  Numbers, equality, negation and disjunction evaluate as
expected.  A universal $\mathbf A \cdot u$ is true at $s$ when the
system derives its open instance, $u$ applied to a fresh variable
$v_0$ under the hypothesis $v_0\,\jnat$, by a proof list whose code is
at most $s$ (the \emph{certificate}), and every numeral instance $u
\cdot \tofn n$ is true; it is false when the system refutes an
instance and that instance is false.  The coinduction paper describes
this evaluation in its appendix ``\textsf{INGA}'s certificate-grounded
semantics''~\cite{coind-paper}.

\medskip\noindent
\fbox{\begin{minipage}{\dimexpr\linewidth-2\fboxsep-2\fboxrule\relax}
\setlength{\parskip}{0.5\baselineskip}%
\paragraph{The idea: the antecedent's truth is read from below.}  The
natural truth clause for a rule-implication would say: $\rkF{k}{\vec
t}{b}$ is true when the host derives $b$ from the antecedent and,
\emph{if the antecedent is true, then $b$ is true}.  That clause cannot
be one clause of a single inductive definition of truth.  An inductive
definition is the least fixed point of its clauses, and it exists in
that form only when every clause is monotone in the relation being
defined.  Here truth would occur in a negative position, as the
hypothesis of an implication: making more antecedents true would make
fewer rule-implications true.

The evaluation removes the negative occurrence.  It reads the
antecedent's truth from a parameter $L$ that is fixed before the
inductive definition is formed, so the clause asks ``if $L$ says that
the antecedent is true, then $b$ is true''.  In
that clause only $b$'s truth belongs to the relation being defined, and
it occurs positively; for every fixed $L$ the evaluation is a monotone
inductive definition.  The parameter is then built from below.  At a
table without self-mention the construction goes rank by rank, each
rank read off the evaluation whose parameter is the ranks below it and
which admits only the constants below it:
\begin{align*}
  \mathrm{Tr}_0 &= \mathrm{Ev}(\varnothing;\ \text{no constant}), &
  \mathrm{Tr}_1 &= \mathrm{Ev}(\mathrm{Tr}_0;\ \rklv < 1), &
  \mathrm{Tr}_2 &= \mathrm{Ev}(\mathrm{Tr}_0, \mathrm{Tr}_1;\ \rklv < 2),
  \quad \ldots\\
  \mathrm{Top} &= \mathrm{Ev}(\mathrm{Tr}_0, \mathrm{Tr}_1, \ldots;\
  \text{all constants}). &&&&
\end{align*}
Here $\mathrm{Ev}(P; K)$ stands for truth in the evaluation at level
parameter $P$ that admits the constants $K$, and $\mathrm{Tr}_r$ is truth
at rank $r$.
The antecedent of a constant of rank $\rklv(k)$ is read at
$\mathrm{Tr}_{\rklv(k)}$, which was fixed before any constant of rank
$\rklv(k)$ or above is evaluated.

At a general table a constant may mention itself, and other constants
of its rank, below a bound on its level slot, so the ranks alone are too coarse, and the construction
goes through the levels, the pairs $(r, \beta)$ of a rank and a slot
level, by well-founded recursion on their order (rank first).  Truth at
the level $\lambda = (r, \beta)$ is
\[
  \mathrm{Tr}_{\lambda} \;=\; \mathrm{Ev}(\mathrm{Tr}_{\mu}
  \text{ for the levels } \mu \text{ below } \lambda;\ \rklv \le r),
\]
and an antecedent is read at $\mathrm{Tr}$ of its own level.  One
formula can be the antecedent of several nodes of a rank $r$, so the
antecedent's level is the level $(r, \ell)$ with $\ell$ the least slot
level of a node of rank $r$ that produces the antecedent; $\ell$ is at
most the slot level of the node at hand.  The constants of rank $r$ are
admitted at $(r, \beta)$,
but an antecedent whose level is not below $(r, \beta)$ is not
consulted there: the parameter answers ``true'' for it, which only
makes the clause's demand on the body unconditional.  For a table without self-mention the two
constructions give the same truths (\cref{thm:sri-compat}).

The table condition is what makes this reading of the antecedent
agree with the antecedent's truth at the top, and the soundness proof
uses it at one step only: in the case of the elimination rule, the
antecedent is true at the top, and the semantic half gives the body
only from its truth at its own level (\emph{level-down}).  Level-down
holds because the top evaluation of a guarded antecedent can be
repeated with rule-implications of lower levels only: where a constant
of the node's own rank occurs beside a guard that is true outright, the
repeated evaluation takes the guard's side of the disjunction
(\cref{thm:app-rimp:levels}).  At the
data of \cref{thm:sri-bad}, whose constant's antecedent is the
constant's own rule-implication at the same slot, this is the step with
no proof, since that antecedent is not guarded for its own rank and
slot level, at any rank function and any slot
(\isn{sri\_bad\_not\_gd}).  Informally, the
antecedent is true at the top, but it is a rule-implication of the
node's own level, which no level below supplies; this
sentence is an explanation, not a theorem, since the facts about the
evaluation are stated for tables only.  The table condition does not
exclude an antecedent that is the slot itself, and there Curry's fixed
point would close the derivation; the number premise of the
introduction rule blocks it, since the fixed point has no value
(\cref{thm:sri-curry}).  Soundness also uses completeness: the
certificate half asks for a derivation, and at the introduction rule
the substituted hypotheses, which are true, are discharged by
derivations, which completeness supplies.  Only the antecedent position
is stratified.  The body occurs positively and may mention constants
of any rank; this is what lets the type-layer table of
\cref{sec:rimp:read} read products over every domain.  The companion
paper explains the same construction at a general order package, with
a worked instance~\cite[subsection ``The certificate
evaluation'']{siga-paper}.

The stratification is \emph{analogous} to the definition of computability predicates by recursion on type
rank in Tait's method~\cite{tait67intensional}, and the collapse of
\cref{thm:sri-bad} is analogous to the collapse of a type theory with
an unstratified universe (Girard's
paradox~\cite{girard72interpretation,hurkens05simplification}).
\end{minipage}}
\medskip

\paragraph{The extension.}  The \emph{extended certificate
evaluation} (\isn{rkh}, \isn{rko}) is \rga's certificate evaluation,
taken at the extended signature, with three changes.
\begin{enumerate}
\item Certificates are derivations in the host.
\item An \emph{admitted} constant is a head, and it collects slots by
  application until it has $\rkar(k)$ of them.
\item One value clause is new.  A full rule-implication
  $\rkF{k}{\vec t}{b}$ is true at $s$ when (i) every slot $t_i$ has a
  value $n_i$; (ii) a host derivation, of code at most $s$, proves $b$
  from the single hypothesis $\rkante_k(\tofn{\vec n})$, the
  antecedent at the slots' numerals; and (iii) if
  the level parameter holds of that antecedent instance at the rank
  $\rklv(k)$, then $b$ is true.
\end{enumerate}
No clause makes a rule-implication false.  Part (ii) is the
certificate half of the clause and part (iii) its semantic half.  The
certificate half is a derivation; the semantic half is an implication
of the metatheory, HOL, between two truths of the evaluation.  The
soundness induction consumes it; once soundness is proved it follows
from the certificate (the first remark after \cref{thm:sri-pgh}).  The evaluation has two parameters: a
\emph{level parameter} $L$, which says of a rank and a formula whether
the formula counts as a true antecedent at that rank and is read only
in part (iii), and the set of admitted constants.

\paragraph{Levels.}  Recall that a level is a pair $(r, \beta)$ of a
rank and a slot level, ordered with the rank first.  Truth at a level
(\isn{sri\_T}) is defined by well-founded recursion on the levels.  A
formula is true at $(r, \beta)$ when it evaluates to true in the
evaluation described next.  That evaluation admits the constants of
rank at most $r$.  Its level parameter, asked about a formula $\psi$
at a rank $r'$, looks at the level $(r', \ell)$: if that level is
below $(r, \beta)$, it answers with the truth of $\psi$ there, and
otherwise with ``true''.  Here $\ell$ is the
\emph{level of $\psi$ at the rank $r'$} (\isn{sri\_lev}): the least
slot level of a node of rank $r'$ whose antecedent is $\psi$, and $0$
when there is no such node, a case the evaluation never reads.\footnote{The
  mechanized definitions are stated at an order package
  (\cref{def:sri-ord}): the recursion is on the order of levels of the
  package, and the level of $\psi$ at the rank $r'$ is taken among the
  slot levels of the nodes producing $\psi$ that are minimal for
  $\prec_{r'}$.  At the numeral order that level is the least slot
  level, as stated here (\isn{sri\_lev\_num}).}  The
\emph{level table} (\isn{sri\_L}) says of a rank $r$ and a formula
$\psi$ whether $\psi$ is true at its own level $(r, \ell)$.  The
\emph{top evaluation} takes the level table as its level parameter and
admits every constant; a formula is \emph{true} when it is true at the
top evaluation.  Each level is a least inductive evaluation with
certificates, not a clause-by-clause truth definition by recursion on a
rank; the levels enter the top evaluation only through the semantic
half; and the table condition is used not in the definition but in the
soundness of the elimination rule.

\begin{thm}[The clause and the level table; classical]
\label{thm:sri-clause}
At every level parameter $L$ and admitted set, a rule-implication at an
admitted constant is true exactly when its slots have values $\vec n$,
the host derives $b$ from $\rkante_k(\tofn{\vec n})$, and $b$ is true if
$L$ holds of $\rkante_k(\tofn{\vec n})$ at the rank $\rklv(k)$.  The
level table and truth at a level are as described above.
\thmnames{\isn{sri\_clause\_I}, \isn{sri\_clause\_E}, \isn{sri\_T\_unf}}{Proof: Appendix~\ref{sec:app-rimp:eval}.  The clause is also in the companion paper~\cite[lemma ``The value clause of a rule-implication'']{siga-paper}, and so is the unfolding of truth at a level (\isn{sri\_T\_unf})~\cite[lemma ``The recursion equation'']{siga-paper}.}
\end{thm}

\begin{thm}[The level table is truth at the top; classical]
\label{thm:sri-Ltop}
At every table, for every constant $k$ and every list $\vec n$ of
$\rkar(k)$ numbers, the level table holds of the antecedent instance
$\rkante_k(\tofn{\vec n})$ at the rank $\rklv(k)$ exactly when that
instance is true.
\thmnames{\isn{sri\_L\_iff\_top}}{Proof: Appendix~\ref{sec:app-rimp:levels}.  Its two directions are also in the companion paper~\cite[lemma ``Level-down'' and corollary ``Level-up'']{siga-paper}.}
\end{thm}

\noindent
The direction from the level table to the top is \emph{level-up}, and
holds for every formula.  The converse, \emph{level-down}, is where the
table condition is used (\isn{sri\_gd\_down}).  The theorem says that
the stratified reading of the antecedent in part (iii) of the clause is,
at a table, the plain one: the body is true if the antecedent is.
Level-down evaluates the comparison of a guard, so the theorem is
stated in the valued host \isn{sri\_hostv}
(Appendix~\ref{sec:app-rimp:param}); the
numeral order is valued (\cref{thm:sri-ord}).

\begin{thm}[Without self-mention the levels are the ranks; classical]
\label{thm:sri-compat}
Let \isn{sri\_LO} be the level table defined by primitive recursion on
the rank alone, as in the first display of this subsection: truth at
rank $r$ is truth in the evaluation whose parameter is the truth at
the ranks below $r$ and which admits the constants of rank below $r$.
At a table without self-mention, \isn{sri\_LO} and the level table
agree at every antecedent instance, and the top evaluation over
\isn{sri\_LO} is the top evaluation, on all
expressions and values.  The hypothesis of both statements is the
locale \isn{sri\_host\_lv} of a valued host at a table without
self-mention.  Both hold at every list of side
premises (Appendix~\ref{sec:app-rimp:param}).  The definition of \isn{sri\_LO} is
displayed in \cref{thm:app-rimp:compat}.
\thmnames{\isn{sri\_LO\_agree}, \isn{sri\_LO\_top}; also the two top evaluations \isn{rkTO} and \isn{rkT}}{Proof: Appendix~\ref{sec:app-rimp:levels}.}
\end{thm}

\begin{thm}[Soundness; classical]
\label{thm:sri-sound}
In every host at a valued package whose extra step preserves the
invariant below, every
judgment $H \vdash c$ of a valid proof list with well-formed
hypotheses holds in the extended certificate evaluation: under every
substitution by expressions well formed at the extended signature
that makes every hypothesis in $H$ true, the instance of $c$ is true.
Every table at a valued package, with no extra step, meets the
assumption, and the numeral order is a valued package
(\cref{thm:sri-ord}).  So $\rgaRI$ is
sound for the extended certificate evaluation at every table $T$.
\isastmt{sri-prf-sound}
\isalegend{a fact of the soundness locale, shown without the locale's assumptions: \isn{kS.valid}~$P$ says that the proof list $P$ is valid, the second hypothesis that $P$ contains the judgment $H \vdash c$, the third that the hypotheses $H$ are well formed at the extended signature, and \isn{sri\_owsjt}~$H$~$c$ is the invariant: the judgment holds in the extended certificate evaluation.}
\thmnames{\isn{sri\_prf\_sound}, \isn{sri\_sound\_noX}}{Proof: Appendix~\ref{sec:app-rimp:sound}.  The same locale fact is the soundness part of the companion paper's theorem, there at the fixed-point rule~\cite[theorem ``Soundness and consistency of the host'']{siga-paper}.}
\end{thm}

\noindent
\emph{Proof idea.}  Induction on the proof list.  The steps of \rga\
and the restated rows follow \rga's own soundness proof for its
certificate evaluation at the extended signature.  At the introduction
rule the certificate half comes from the premise's derivation, moved
to the slots' numerals, and the semantic half from the fact that truth
at a level is truth at the top (\emph{level-up}), the antecedent's
congruence along the slots' values, and the premise's soundness.  At the elimination
rule the clause supplies a value for each slot and the semantic half;
the antecedent is true at the top; by the table condition it is guarded
for its own level, so its truth at the top is truth at that level
(\emph{level-down}, \cref{thm:sri-Ltop}), and the semantic half gives the
truth of $b$.  This is the only use of the table condition in the
soundness proof.  Level-down is also where the proof uses that the package is valued:
at a guard whose left disjunct is true outright, it uses the
value of the comparison in the host's evaluation, and a value in \rga's
certificate evaluation is a value in the host's evaluation at every
level parameter and admitted set (\isn{sri\_rga\_value}).

\begin{thm}[Derivability is truth; classical]
\label{thm:sri-true}
For every formula $c$ well formed at the extended signature, open or
closed, $\rgaRI$ derives $c$ from no hypotheses exactly when $c$ is
true.  The completeness half holds at every level parameter and every
admitted set.
\isastmt{sri-true-iff}
\isalegend{a fact of the soundness locale: \isn{wftx}~$E$ is well-formedness at the extended signature, $\vdash$ is the host's derivability, and \isn{rkT}~$s$~$c$ at the value True says that $c$ is true at the top evaluation with step count $s$.}
\thmnames{\isn{sri\_true\_iff}, \isn{sri\_complete\_open}}{Proof: Appendices~\ref{sec:app-rimp:compl} and~\ref{sec:app-rimp:cons}.  Also in the companion paper, the first at the fixed-point rule, the second at every host~\cite[theorems ``Soundness and consistency of the host'' and ``Completeness for the evaluation'']{siga-paper}.}
\end{thm}

\noindent
So $\rgaRI$ is sound and complete for the extended certificate
evaluation, at every table $T$.  Completeness here is not completeness
with respect to a model: a true formula is witnessed, by the definition
of the evaluation, by certificates that are host derivations, and the
completeness proof assembles a derivation from them.  It reads only
certificates, which is why it holds at every level parameter.  The
soundness proof uses it: at the introduction rule, true hypotheses are
discharged by deriving them.

\begin{thm}[Consequences of soundness; classical]
\label{thm:sri-cons}
At every table $T$, $\rgaRI$ does not derive $0 = 1$; it never derives a
formula and its negation from no hypotheses; a disjunction it derives
from no hypotheses has a disjunct it derives (the disjunction
property); and a universal it refutes from no hypotheses has a numeral
instance it refutes (the \emph{witness fact}; in standard terms the numerical
existence property, stated for refuted universals).
\isastmt{sri-consistent}
\isastmt{sri-disj-prop}
\isalegend{facts of the soundness locale; $\vdash$ is the host's derivability.}
\thmnames{\isn{sri\_consistent}, \isn{sri\_disj\_prop}; also \isn{sri\_not\_all\_witness}}{Proof: Appendix~\ref{sec:app-rimp:cons}.  Also in the companion paper, there at the fixed-point rule~\cite[theorem ``Soundness and consistency of the host'' and corollary ``Disjunction, witness and read-back properties'']{siga-paper}.}
\end{thm}

\begin{thm}[Internalized entailment; classical]
\label{thm:sri-ri}
At numeral slots, $\rgaRI$ derives $\rkF{k}{\tofn{\vec n}}{b}$ from no
hypotheses exactly when it derives $b$ from the single hypothesis
$\rkante_k(\tofn{\vec n})$.  At any slots and any body, $\rgaRI$ never
derives the negation of a rule-implication from no hypotheses.
\thmnames{\isn{sri\_ri\_iff}, \isn{sri\_ri\_not\_refuted}}{Proof: Appendix~\ref{sec:app-rimp:cons}.  Both parts are also in the companion paper: the first, there at the fixed-point rule, is its read-back property~\cite[corollary ``Disjunction, witness and read-back properties'']{siga-paper}, and the second is in its text~\cite[subsection ``What a host offers and withholds'']{siga-paper}.}
\end{thm}

\noindent
A conditional can be an implication, one formula of the system (in
\rga, $\chi \limp \psi$ is $\neg\chi \lor \psi$); an \emph{entailment}, a derivation of
the consequent under the antecedent as hypothesis; or a rule, a closure
property of derivability.  At numeral slots the rule-implication is an
entailment written as a formula: a derivation of it is a derivation of
$b$ under the antecedent, no more.  It is not an implication in \rga's
sense, which is a disjunction.  Rule-implications are true-only: the evaluation
gives them no value but ``true'' (\isn{sri\_ri\_value}), so the sound
host never refutes one.

\paragraph{The certificate interface.}  The coinduction paper collects,
for its system \textsf{INGA}, six conditions on a pair of predicates
``true'' and ``false'' as the interface \isn{cert\_iface}~\cite[appendix
``\textsf{INGA}'s certificate-grounded semantics'']{coind-paper}: a
true universal has a certificate at a fresh variable, a false
universal has a false instance, a true disjunction has a true disjunct,
a true negation has a false argument, nothing is both, and \rga's
theorems are true.  The host meets a verbatim copy of these conditions
with derivability as truth and refutability as falsity.

\begin{thm}[The host meets the certificate interface; classical]
\label{thm:sri-pg}
At every table $T$, $\rgaRI$ meets the six conditions with ``true'' read as
derivability from no hypotheses and ``false'' as refutability.
\thmnames{\isn{sri\_cert\_iface}, \isn{sri\_pg}}{Proof: Appendix~\ref{sec:app-rimp:cons}.}
\end{thm}

\noindent
The interface is a consequence of the stronger statement that the host
is proof-grounded in the sense of \cref{sec:base:cat}.  The extended
certificate evaluation of this subsection is the host's certificate
evaluation: it agrees with computation, and each of its two formers
that computation does not settle, the universal and the
rule-implication, is true only when the host derives the premises of
the former's introduction rule and what those premises say is true.

\begin{defi}[The predicate of a proof-grounded host]
\label{def:sri-pgh}
The predicate \isn{sgm\_pg} of a host says three things: the data are
a host; one step of a proof list is checked by a primitive recursive
function on codes; and for every formula $c$ well formed at the
extended signature, open or closed, the host derives $c$ from no
hypotheses exactly when $c$ is true at the top of the extended
certificate evaluation.
\thmnames{\isn{sgm\_pg}}{This is the companion paper's definition~\cite[definition ``Proof-grounded host'']{siga-paper}.}
\end{defi}

\begin{thm}[At tables computable on codes, the host is proof-grounded; classical]
\label{thm:sri-pgh}
At every table $T$ computable on codes
(\cref{thm:sri-tabre}), at a valued order package
(\cref{def:sri-ord}), the host $\rgaRI$ satisfies the predicate of
\cref{def:sri-pgh}.  In
particular $\rgaRIM$, the host at the type-layer table of
\cref{sec:rimp:read}, at the numeral order, satisfies it.  At every
sound host, every theorem that is well formed in \rga's language is
true in the omega model $\Mw$.
\isastmt{grk-pg}
\isalegend{the predicate of \cref{def:sri-pgh} at the numeral order (\isn{sri\_nlt}, \isn{sri\_nR}), at the type-layer table (\isn{grk\_E}, \isn{grk\_ar}, \isn{grk\_lv}, \isn{grk\_ante}) and with no extra step (\isn{sri\_noX}).}
\thmnames{\isn{sgm\_noX\_pg}, \isn{grk\_pg}, \isn{sri\_base\_omega\_true}}{Proof: Appendix~\ref{sec:app-rimp:cons}.  The companion paper proves the predicate for its hosts with the fixed-point rule, by the same route~\cite[theorem ``Hosts are proof-grounded'', \isn{sri\_tab\_rev.sgm\_gfix\_pg}, and lemma ``Proof-groundedness and soundness'']{siga-paper}.}
\end{thm}

\noindent
\emph{Proof idea.}  The theorem composes three facts: the host with no
extra step is a host, its step relation is primitive recursive on
codes (\cref{thm:sri-re}), and it is sound (\cref{thm:sri-sound}); for
a host with primitive recursive steps, soundness is equivalent to the
predicate (\isn{sgm\_pg\_iff}), by \cref{thm:sri-true}.  The
derivable judgments of such a host are recursively enumerable
(\isn{sgm\_noX\_re}, which restates \cref{thm:sri-re}).  For a table that is not computable on codes,
\cref{thm:sri-sound,thm:sri-true} still give soundness and
completeness, and no enumerability is claimed.

Two remarks place the theorem.  First, the clause of the
rule-implication, as defined, has a semantic half beside the
certificate: the antecedent's truth at its own level implies the
body's truth.  This is the half ``what those premises say is true'' of
the definition in \cref{sec:base:cat}, and it is what the universal's
clause asks too (every numeral instance true).  At a sound host that
half follows from the certificate (\isn{sri\_cert\_only}), and an
evaluation that is certificate-only in every clause, the universal's
included (\isn{rkof}), has the same
truths (\isn{sri\_cert\_full}, \isn{sri\_true\_iff\_full}); the
certificate-only evaluation is not the defining one, because a system
that proved a truth-teller could satisfy the corresponding soundness
condition for it.  Second, the rule-by-rule locale
\isn{gsem\_sound} of \cref{sec:base:cat} is stated for step relations
over \rga's own syntax, and no instance of it contains the host's
steps at a nonempty table (\isn{sri\_not\_gsem\_sound}): the
introduction rule concludes a rule-implication, which is not well
formed in \rga's language.  That is a fact about the scope of the
locale.  The fact \isn{sri\_base\_gsem\_sound} gives the locale's
consequences for the restriction of the host to \rga's language, with
every host theorem in that language taken as a one-step certificate
(the step ignores the proof list); the omega-model clause of
\cref{thm:sri-pgh} is its consequence.

\paragraph{The table condition cannot be dropped.}

\begin{thm}[Without a table condition, $0 = 1$; classical]
\label{thm:sri-bad}
Take one constant $10$ of arity $1$ whose antecedent at a slot $t$ is
its own rule-implication $\rkF{10}{t}{0 = 1}$.  These data meet the
first three conditions of \cref{def:sri-tab}.
They fail the fourth: at every rank function and every numeral slot the
antecedent is not guarded for the constant's rank and the slot's value
(at every order package whose reading
is irreflexive at the slot's value, as $<$ is), and the property
of tables without self-mention fails as well.  The host's step relation at these data
derives $0 = 1$ from no hypotheses.  The data are a table at no rank
function, and at no order package either.
\thmnames{\isn{sri\_bad\_bot}, \isn{sri\_bad\_not\_gd}; also \isn{sri\_bad\_conds}, \isn{sri\_bad\_lv\_fails}, \isn{sri\_bad\_not\_tab}}{Proof: Appendix~\ref{sec:app-rimp:control}.  The same data are the companion paper's control of the guard condition, there in the rules taken with no table condition~\cite[theorem ``The controls'']{siga-paper}.}
\end{thm}

\noindent
\emph{Proof idea.}  Let $G = \rkF{10}{0}{0 = 1}$, so that the
antecedent at the slot $0$ is $G$ itself.  The derivation has five
judgments: (1) $G \vdash G$ by hypothesis; (2) $G \vdash 0 = 1$ by
elimination from (1) used twice, once as the rule-implication and once
as its antecedent; (3) $\vdash 0\,\jnat$; (4) $\vdash G$ by
introduction from (3) and (2); (5) $\vdash 0 = 1$ by elimination from
(4) used twice.

The theorem shows that the soundness theorem
(\cref{thm:sri-sound}) cannot drop its table condition: with the first three
conditions alone the host can be inconsistent.  It does not show that
the particular restrictions of the guard discipline are necessary, nor
that all data failing the discipline give an inconsistent host.  The step of the soundness proof
that has no proof at these data is level-down in the elimination case
(steps (2) and (5)), as explained in the boxed overview of
\cref{sec:rimp:eval}.

\paragraph{The Curry fixed point.}  The other restriction, numbers in
the slots, is what stops Curry's construction when the antecedent at a
slot is the slot itself (an antecedent that meets the table
condition).  Let $k$ have arity $1$ and let $Y$ be the fixed point of
$\lambda y.\, \rkF{k}{y}{0 = 1}$, built from \rga's fixed-point
combinator, two head steps from $\rkF{k}{Y}{0 = 1}$.  At a table with
$\rkante_k(t) = t$, Curry's six steps go through under the hypothesis
$Y\,\jnat$: the host derives $0 = 1$ from it
(\isn{sri\_cfix\_conditional}); the elimination half uses no such
hypothesis (\isn{sri\_cfix\_elim}).

\begin{thm}[The fixed point is no number; classical]
\label{thm:sri-curry}
At every table, at a constant of arity $1$, the fixed point $Y$ has no
value, at any level parameter, admitted set and step count; so the
sound host does not derive $Y\,\jnat$, and the introduction
rule of \sri cannot fire at $Y$.
\thmnames{\isn{sri\_cfix\_no\_value}, \isn{sri\_cfix\_not\_N}}{Proof: Appendix~\ref{sec:app-rimp:control}.  The companion paper uses both facts at its control table~\cite[proposition ``A control for the slot premises''; subsection ``The strictness control'']{siga-paper}.}
\end{thm}

\noindent
A value of $Y$ would need a value of its own slot at a smaller step
count.  The rule-implication at $Y$ is not derivable either, nor are
$Y$ and its negation (\isn{sri\_cfix\_F\_not\_derivable},
\isn{sri\_cfix\_independent}).  The two controls together show both
restrictions at work: without a table condition the host can collapse
(\cref{thm:sri-bad}), and with it the number premise is exactly what the
Curry fixed point fails.  The consistency of the host rests on
\cref{thm:sri-sound}, not on these controls.  The second control is
conditional as stated here: it shows that the sound host does not
derive the premise.  The companion paper's control is the unconditional
form (\isn{rga.scs\_curry}, \isn{rga.scs\_consistent}): at a
table with one constant whose antecedent is its slot, the host is
sound, and the host's rules with the number premise removed from the
introduction rule, and nothing else changed, derive
$0 = 1$ in eight steps.

\subsection{The type-layer table and the third instance}
\label{sec:rimp:read}

From here on, \emph{former} has the one sense of \cref{sec:tcodes}:
the function that the product clause of the reading applies, which
the type-layer table realizes by rule-implications.  The third
instance of the reading at codes is the reading of \cref{sec:tcodes},
which interprets each
judgment of the calculus as a family of host derivations, taken in this
host.

This instance uses the unguarded form of the former-parametric
interface (\cref{thm:tk-rimhost}): \cref{sec:tcodes} states the reading
with the product clause's conditional, from the clause's hypothesis to
the relation of the codomain, replaced by an abstract former
$\mathit{imp}(D, x, x', w, \vec e, b)$ of the domain's canonical datum
$D$, the three variables $x, x', w$ that the clause binds, the
environment entries $\vec e$ and the codomain's relation $b$.  In the
first two instances the former is \rga's implication, whose
introduction rule is the deduction theorem at a decided hypothesis.
The unguarded interface \isn{rim\_host\_top} asks the former to commute
with substitution and to preserve well-formedness, and asks two rules:
introduction from a derivation of $b$ under the product clause's
hypothesis, when $x, x', w$ and $\vec e$ are numbers; and modus ponens.
These are the two rules of a rule-implication (\cref{thm:sri-rules})
whose slots are $x, x', w, \vec e$ and whose antecedent is the
hypothesis; the number premises are the introduction rule's premises
on the slots.  The rest of the interface concerns the host calculus:
\rga's rules, the strip property and number induction at every body of
the extended signature.  The type-layer table makes the
identification.

\begin{defi}[The type-layer table]
\label{thm:grk-tabdef}
The table has one constant for each pair $(D, n)$ of a type datum
(any type expression of the type syntax, the universe's included) and
a number of environment slots, with a code of at least $1000$ given
by an injective encoding; the reading uses only the constants of
canonical data.  The constant of $(D, n)$ has arity $3 + n$
(the three bound variables, then the slots) and rank the size of $D$
(its number of type constructors), and its antecedent is the product
clause's hypothesis at $D$, under the identity closing, read off the
slots: the relation of $D$, or the witnessed matrix when $D$ is
positive.  The former is the rule-implication of the constant keyed by
$D$ and the number of slots.
\thmnames{\isn{grk\_imp}, \isn{grk\_ante}}{In full in Appendix~\ref{sec:app-rimp:tab}.}
\end{defi}

\noindent
The constants are keyed by the datum together with the number of
slots, not by the datum alone, so that the former is defined at every
slot count and obeys an equational substitution law
(\isn{grk\_imp\_impX}).  The reading uses only the keys whose number of
slots is the datum's number of free object variables; the other
constants are never used, and they meet the conditions of a table like
the rest.  The antecedent's definition is not
circular: it unfolds the hypothesis at the former, never the
antecedent.  $\Tm$ denotes this table, the type-layer table, and
$\rgaRIM$ the host at it with no extra step.

\begin{thm}[A table without self-mention, and a sound host; classical]
\label{thm:grk-tab}
The type-layer table is a table without self-mention
(\cref{thm:sri-tab-lv}), and so a table: it meets the four conditions
of \cref{def:sri-tab}.
Hence $\rgaRIM$ is sound for the extended certificate evaluation and
does not derive $0 = 1$.  The first two statements hold at
every order package with closed, well-formed comparisons (\cref{thm:sri-tab-lv});
soundness is stated at the numeral order (\cref{def:sri-ord}).
\thmnames{\isn{grk\_tab\_lv}, \isn{grk\_sound}}{Proof: Appendix~\ref{sec:app-rimp:tab}.}
\end{thm}

\noindent
The property of tables without self-mention is the substance.  In the
hypothesis at $D$ a
constant of the table occurs only where $D$ has a product subterm, and
there it is keyed by the canonical datum of that product's domain,
which is strictly smaller than $D$ (\isn{rim\_per\_Wlv}), so the
constant has a lower rank.  Identity
types put only codes of objects into the formula, so domains that
contain object expressions add no constants.  At this table the
evaluation reads antecedents by rank alone: no antecedent mentions a
constant of its own rank, and by \cref{thm:sri-compat} the level table
is the one defined by recursion on the rank.  The rank of a constant
is the size of its type datum, so the strata are indexed by type size.
The level slot does no work here.

\begin{thm}[The third instance; classical, each relation instance a derivation in $\rgaRIM$]
\label{thm:grk-read}
$\rgaRIM$ with the former of \cref{thm:grk-tabdef} meets the unguarded
interface.  Hence every judgment derivable in $\Mc$ over a context valid
in $\Mc$ holds in the reading in this host: for every host context and
every pair of related closings of the judgment's context, the host
derives the relation instance at the compiled codes.
\isastmt{grk-soundT}
\isalegend{\isn{gml\_der} is $\Mc$; the second hypothesis says that the context of $J$ is valid in $\Mc$; and \isn{rim\_holds}~\isn{grk\_ent}~$(\lambda\_.\ \mathrm{True})$~\isn{grk\_imp}~$J$ says that $J$ holds in the reading in $\rgaRIM$ (\isn{grk\_ent} is its derivability), at the trivial guard and the former \isn{grk\_imp} of \cref{thm:grk-tabdef}.}
\thmnames{\isn{grk\_rim\_host\_top}, \isn{grk\_soundT}}{Proof: Appendix~\ref{sec:app-rimp:read}.}
\end{thm}

\noindent
The reading covers products over every domain, $\Sigma$, $+$, the
finite types, $\NT$ and extensional identity, with no guard on product
domains and no totality rule in the host; there is no universe.  The
context hypothesis is that of \cref{thm:tk-soundT}.  The reading's
product clause contains no implication connective of \rga: the
rule-implication constants stand in its place.\footnote{\rga's
  implication rules do occur in the theorem's dependency cone, inside
  \rga\ derivations of lemmas that the reading's kit uses; this is an
  observation recorded in \isn{GRK\_Check}, not a test.}  The theorem is an instantiation
of the generic soundness theorem of \cref{sec:tcodes} through the two
rules of \cref{thm:sri-rules}, and it uses no soundness of the host:
the test theory \isn{GRK\_Check} checks at build time that the facts
\isn{grk\_sound}, \isn{sri\_sound\_noX}, \isn{sri\_prf\_sound} and
\isn{sri\_provable\_true} are absent from its dependency cone.

\emph{The ranks at an example.}  A type's size counts its type
constructors: $\NT$ has size $1$, and a product has size one more than
the sum of its components' sizes, so $\NT \to \NT$ has size $3$ and
$(\NT \to \NT) \to \NT$ size $5$.  At $(\NT \to \NT) \to \NT$ the
product clause is the rule-implication of the constant of the datum
$\NT \to \NT$, of rank $3$.  Its antecedent at its slots is the
relation of $\NT \to \NT$, itself a rule-implication of the constant of
the datum $\NT$, of rank $1 < 3$; its body, the relation of $\NT$,
contains no constant (\isn{grk\_ex\_PiPi\_unfold}, \isn{grk\_ex\_ante},
\isn{grk\_ex\_levels}).  The table condition bounds only the
antecedent.  At $\NT \to (\NT \to \NT)$, by the definition of the
relation, the product clause is the rule-implication of the constant of
the datum $\NT$, of rank $1$, and its body, the relation of $\NT \to
\NT$, contains that same constant of rank $1$; the body is not
stratified.

Since rule-implications are never refuted (\cref{thm:sri-ri}), the host
refutes, from no hypotheses, no relation instance at a product type.  This is argued, not
mechanized: a refuted universal has a refuted numeral instance, and the
innermost formula of the product clause is a rule-implication.  So in
this host a reading can tell two codes apart at a product type only by
a non-derivation, never by a refutation.

\subsection{Values and consistency}
\label{sec:rimp:val}

This subsection draws the reading's consequences for closed judgments:
numeral values of the compiled code, a quantified totality sentence,
and the consistency of the calculus.  The values and the consistency
use the host's soundness; the totality sentence
(\cref{thm:grk-total}) does not.

\begin{thm}[Numeral values in the host; classical, each value statement a derivation in $\rgaRIM$]
\label{thm:grk-codeval}
For a closed element $c : \NT$ of $\Mc$, $\rgaRIM$ derives that
$\Ccl{c}$ has a value (an existential with no numeral named), and
there is exactly one number $n$ such that the host derives
$\Val(\Ccl{c}, \num{n})$.  For a closed $f : \NT \to \NT$ and every
$m$ there is exactly one $n$ such that the host derives that the code
of $f$ applied to the numeral code of $m$ has the value $\num{n}$.
\thmnames{\isn{grk\_codeval\_N}, \isn{grk\_codeval\_fun}}{Proof: Appendix~\ref{sec:app-rimp:val}.}
\end{thm}

\noindent
\emph{Proof idea.}  The closed reading at $\NT$ is an existential
derived by the host.  The witness comes from the host's own soundness:
a closed existential that the sound host derives has a numeral instance
that it derives (\isn{grk\_rk\_exq\_wit}, from the witness fact of
\cref{thm:sri-cons}), and a numeral equation that it derives is true,
which gives uniqueness (\isn{grk\_rk\_num\_eq}).  So the theorem is
a corollary of the reading's totality statement at $\NT$ and the host's
witness fact.  \isn{GRK\_Check} checks at build time that the proof does not go
through omega-soundness.\footnote{\isn{GRK\_Check} checks
  that the listed omega-soundness facts of \rga\ and \oga\
  (\isn{rga\_omega\_sound}, \isn{omega\_sound} and three more) and every
  fact of a theory whose name begins with \isn{RGA\_Omega} are absent
  from the cone, and that no proposition in the cone mentions \rga's
  omega valuation or the omega-model locale.}  The host-level statements have no counterpart in
\cref{sec:tcodes}, whose instances concern other hosts.

The value is invariant under the calculus's equality: if $\Mc$ derives
$a = b : \NT$ for closed $a$ and $b$, the two compiled codes have one
common value in the host (\isn{grk\_codeval\_N\_eq}) and in \rga\
(\isn{grk\_codeval\_N\_eq\_rga}), so by uniqueness the value is a
function of the equality class.  As for $\Mpos$ (the discussion after
\cref{thm:tk-codeval}), one direction between the calculus's
equations and the values is mechanized: when $\Mc$ derives $c = \Sx^n
0 : \NT$ for a closed $c$, \rga\
derives that the code of $c$ has the value $\num n$
(the second clause of \cref{thm:gmd-codeval}).  The converse is not obtained for $\Mc$
either: a canonicity theorem of this kind is the open problem stated
there.

\begin{thm}[Unique numeral values of the compiled code, derived in \rga: a second proof; classical]
\label{thm:grk-codeval-rga}
For every closed element $c : \NT$ of $\Mc$ there is exactly one $n$
such that \rga derives $\Val(\Ccl{c}, \num{n})$, and likewise for the
code of a closed $f : \NT \to \NT$ applied to the numeral code of each
$m$.
\thmnames{\isn{grk\_codeval\_N\_rga}, \isn{grk\_codeval\_fun\_rga}}{Proof: Appendix~\ref{sec:app-rimp:val}.}
\end{thm}

\noindent
This is the same HOL proposition as the instance at \oga\ of
\cref{thm:tk-codeval-rga} (\isn{gpg\_codeval\_N\_oga},
\isn{gpg\_codeval\_fun\_oga}).  The identity is checked at build time
by a test theory, \isn{GRK\_Same}, which compares the two exported
propositions up to renaming of bound variables and fails the build if
they differ; a control confirms that it fires on a different
statement.  So the theorem is not new as a statement; the proof is a
second one, free of omega-soundness and of the totality rule.  It
passes from the host's numeral witness for the machine run to \rga\ by
\rga's \emph{closed-value theorem} (\isn{closed\_val}: if \rga\ derives
that a closed expression is a number, it derives that the expression
equals some numeral), which rests on \rga's soundness and completeness
at closed values for its evaluation semantics~\cite{rga-paper}, and it
compares the two sides in the host.  The conclusion is about \rga\
while the warrant, the facts the result rests on, includes the host's.
It is a termination statement
for the compiled code, with the value derived in \rga, and not a
reading of $\Mc$ in \rga.

The pointwise totality at $\NT \to \NT$ has, in the host, a quantified
form for the full calculus, as it has in \rga\ for the positive-domain
sub-calculus (\cref{thm:tk-totall}).

\begin{thm}[A quantified totality sentence in the host; classical, the conclusion a derivation in $\rgaRIM$]
\label{thm:grk-total}
For every closed element $f : \NT \to \NT$ of $\Mc$, $\rgaRIM$
derives from no hypotheses the single sentence
\[
  \forall m.\; \per{\NT}\bigl(\cmapp{\Ccl{f}}{\hat m},\,
    \cmapp{\Ccl{f}}{\hat m}\bigr)
\]
of \cref{thm:tk-totall}, $\hat m$ the numeral code of the bound number
variable $m$.  The sentence is well formed in \rga's own syntax, so it contains no constant of the
table, and it is closed, so it is a sentence of \rga's language that the host derives.
Below, $\Tot{f}$ denotes this sentence, \emph{the totality sentence of
the compiled code of $f$}.
\thmnames{\isn{rga.grk\_total\_fun\_all}, \isn{rga.grk\_total\_fun\_all\_wft}; also \isn{rga.gmd\_tot\_closed}}{Proof: Appendix~\ref{sec:app-rimp:val}.}
\end{thm}

\noindent
The proof is that of \cref{thm:tk-totall} with the host's closed
reading (\cref{thm:grk-read}), the host's product elimination at the
rule-implication constant of the domain, and the host's universal
introduction.  It uses no soundness of the host: the test theory
\isn{GRK\_TotCheck} checks at build time that the cones of the two
statements contain none of the host's soundness, consistency, witness
and disjunction facts and none of \rga's, and that the first contains
the host's closed reading and the universal introduction.

These conclusions, here and in \cref{thm:tk-totall}, are single
derivations of single quantified sentences.  \rga\ itself does not
derive all of these sentences beyond the positive-domain sub-calculus,
and so $\rgaRIM$ is not conservative over \rga\ for \rga's language:
that is \cref{thm:gmd-nottot} of \cref{sec:rimp:price}.

\begin{thm}[Consistency of the universe-free calculus, a second proof; classical]
\label{thm:grk-con}
$\Mc$ derives no closed element of $\Fin{0}$ and does not derive
$0 = \Sx\,0 : \NT$.
\thmnames{\isn{grk\_consistent\_calc}}{Proof: Appendix~\ref{sec:app-rimp:val}.}
\end{thm}

\noindent
The proposition is that of \cref{thm:tk-conT} at \oga\
(the identity is checked by the same test
theory, \isn{GRK\_Same}), and the proof is a
second one (row~10 of \cref{tab:routes}, which lists every route): the
readings of the two judgments are refuted in $\rgaRIM$ by the generic
refutations of \cref{sec:tcodes}, and this host is consistent by
\cref{thm:grk-tab}.  The warrant is a HOL theorem with no hypothesis:
the host's soundness for the extended certificate evaluation,
which uses the table condition.  The proof goes through no host with
\ati, and \isn{GRK\_Check} checks that the omega-soundness facts are
absent from its cone, as for \cref{thm:grk-codeval}.

\begin{thm}[An example; classical]
\label{thm:grk-ex}
The code of $(\lambda f.\, f\,0)(\lambda y.\, y)$, at the type
$\NT$, has in $\rgaRIM$ exactly the numeral value $0$.
\thmnames{\isn{grk\_ex\_app\_zero}}{Proof: Appendix~\ref{sec:app-rimp:val}.}
\end{thm}

\noindent
The element $\lambda f.\, f\,0$ has type $(\NT \to \NT) \to \NT$, a
product over a domain that is not positive, outside the first instance
of \cref{sec:tcodes}.  Introduction at the rank-$3$ constant happens
inside \cref{thm:grk-read}, and the application is read by elimination
at that constant (\isn{grk\_ex\_app\_read}).  The value $0$ comes from
a run of the machine in \rga, which uses no reading
(\isn{grk\_ex\_app\_val}); uniqueness comes from the host's soundness.

\paragraph{Curry at the product former.}  The controls of
\cref{thm:sri-curry} have counterparts at the type-layer table, where
every constant has arity at least $3$.  The fixed point fills every
slot of the former.

\begin{thm}[The fixed point at the product former; classical]
\label{thm:grk-curry}
For every datum $D$, let $Y_D$ be the fixed point of $\lambda y.\,
\rkF{k}{y, y, y}{0 = 1}$ at the constant $k$ of $(D, 0)$, which is the
product clause's former for a closed datum $D$.  Then $Y_D$ has no
value, $\rgaRIM$ does not derive $Y_D\,\jnat$, and the host derives the
former at $Y_D$ for no body.  The same holds at every key $(D, n)$ with
the fixed point in all $3 + n$ slots.  From the hypothesis $Y_D$ at
$D = \PiT{\Fin{0}}{\Fin{0}}$, the host derives $0 = 1$.
\thmnames{\isn{grk\_curry\_no\_value}, \isn{grk\_curry\_former\_not\_derivable}}{Proof: Appendix~\ref{sec:app-rimp:curry}.}
\end{thm}

\noindent
The last fact is a control, and it does not contradict soundness: at a
closed datum whose relation $\rgaRIM$ derives outright, the antecedent
at the fixed point's slots is derivable, so the fixed point as a
hypothesis gives $0 = 1$.  Soundness says only that a derivation from
true hypotheses has a true conclusion.  The fixed point is not true,
since it has no value, so a derivation from it says nothing about
truth; and since it is not derivable, no cut removes the hypothesis.
The conditional derivation of
\cref{thm:sri-curry} under the hypothesis that the slot is a number does
not transfer to this table, since the antecedent here reads its slots
only as codes; no theorem says that it fails.

\subsection{The type package is not free}
\label{sec:rimp:price}

The host at the type-layer table derives a sentence of \rga's language
that \rga\ does not derive.  The sentence is the totality sentence of
the compiled code of one element of $\NT \to \NT$ of $\Mc$, a term for
the diagonal function of the RGA paper's calibration of
\rga~\cite{rga-paper}.

\paragraph{The diagonal function.}  The RGA paper calibrates the
functions that \rga\ derives total against a family of fast-growing
functions indexed by Veblen terms; the class theorem uses those in
normal form below one fixed term~\cite[subsection ``Which Functions Are Derived Total'',
theorem ``the class'', \isn{fgw\_class}]{rga-paper}.  A function
$\varphi$ is \emph{derived total by a closed term} when some closed
term $t$ of \rga\ has the values of $\varphi$ in the omega model at
every numeral and \rga\ derives $\forall x.\; (t \cdot x)\,\jnat$.  The
\emph{diagonal function} $\dgF$ of that paper (\isn{fgwD}) is
eventually above every function of the family, and it is derived total
by no closed term~\cite[theorem ``the diagonal function'',
\isn{fgw\_D\_dom\_all}, \isn{fgw\_D\_not\_tot}]{rga-paper}.

\paragraph{The term.}  Write $\NT^{\to}$ for $\NT \to \NT$ and
$\NT^{\to\to}$ for $\NT^{\to} \to \NT^{\to}$.  The term $\dgT$
(\isn{gmdD}) is built in $\Mc$ from the recursor $\recN$ at the three
motives $\NT$, $\NT^{\to}$ and $\NT^{\to\to}$:
\begin{align*}
  \mathrm{It}\;T\;n\;h &= T^{n}(h) && \text{recursor at $\NT^{\to}$, for $T : \NT^{\to\to}$,}\\
  T_0\;h\;x &= \Sx\,\bigl(h^{x+2}(x)\bigr) && \text{recursor at $\NT$,}\\
  L_0 = T_0,\quad L_{j+1}\;h\;x &= \mathrm{It}\;L_j\;(x+1)\;h\;x && \text{recursor at $\NT^{\to\to}$,}\\
  \dgT\;m &= \mathrm{It}\;L_{m+1}\;(m+1)\;\Sx\;m.
\end{align*}
The type $\NT^{\to\to}$ is a product over the domain $\NT^{\to}$, which is not a
positive type (\isn{gmk\_ex\_neg\_guard}).  $\Mc$ derives $\dgT : \NT \to \NT$ in the empty context
(\isn{gmd\_D\_der}), and at every numeral $m$ it derives the equation
$\dgT\,\num{m} = \num{\dgF(m)} : \NT$ (\isn{gmd\_D\_eq}); these are
derivations of the type calculus, not of \rga.  The term model of
\cref{sec:tcalc:tm} gives the same values (\isn{gmd\_D\_tm},
\isn{gmd\_D\_red}).

In type-theoretic terms $\dgT$ is, by its definition, a term of
G\"odel's System~T written in $\Mc$, with recursion at the types $\NT$,
$\NT^{\to}$ and $\NT^{\to\to}$ (argued: $\Mc$ has no System~T typing,
and no map from System~T into $\Mc$ is defined).  The \rga\ paper's
theorem ``a term of the System~T fragment'' is the corresponding fact
for a closed term of \rga's own syntax with recursion at the same three
types~\cite{rga-paper}; \cref{thm:gmd-nottot} is its counterpart for
the compiled code of a term of $\Mc$.

\begin{thm}[\rga\ does not derive the totality sentence of the compiled code of the diagonal term; classical]
\label{thm:gmd-nottot}
Let $\dgT$ be the diagonal term and $\Tot{\dgT}$ the totality sentence
of its compiled code.
\begin{enumerate}
\item \rga\ does not derive $\Tot{\dgT}$ from no hypotheses.
\item \rga\ derives every numeral instance of that sentence: at every
  $m$, that the code of $\dgT$ applied to the numeral code of $m$ has
  a value.
\item The sentence is true in the omega model $\Mw$, \rga's least
  model of computation, in which a universal is true when every numeral
  instance is true.
\item The host $\rgaRIM$ derives the sentence from no hypotheses.
\item So $\rgaRIM$ is not conservative over \rga\ for the sentences of
  \rga's language: some closed formula well formed in \rga's syntax is
  derived by the host from no hypotheses and not by \rga.
\end{enumerate}
\isastmt{gmd-not-tot}
\isastmt{gmd-not-conservative}
\isalegend{$\vdash$ is \rga's derivability and \isn{grk\_ent} that of $\rgaRIM$; the sentence of the first display is $\Tot{\dgT}$, with \isn{gmdD} the term $\dgT$; in the second, \isn{wft} is well-formedness in \rga's syntax.}
\thmnames{\isn{rga.gmd\_not\_tot}, \isn{rga.gmd\_inst}, \isn{rga.gmd\_true}, \isn{rga.gmd\_host\_tot}, \isn{rga.gmd\_not\_conservative}}{}
\end{thm}

\noindent
\emph{Proof idea.}  Part~4 is \cref{thm:grk-total} at $\dgT$, and
part~2 is \cref{thm:grk-codeval-rga}.  For part~1, the totality
sentence is a $\forall\exists$ sentence over an equation of terms: at
every $m$ there is a value of the code at $m$.  The RGA paper
bounds the least witnesses of such a sentence that \rga\ derives by a
function of the family~\cite[theorem ``from above'',
\isn{fgw\_pi2\_bound\_vit}]{rga-paper}.  The witness at $m$ is the
machine value of the code of $\dgT$ at $m$, which is unique
(\cref{thm:grk-codeval-rga}) and equals $\dgF(m)$
(\cref{thm:gmd-codeval}); and $\dgF$ is eventually above each of the
bounding functions (\isn{fgw\_D\_dom}).  The equations $\dgT\,\num m =
\num{\dgF(m)}$ are proved by value predicates over the closed terms of
$\Mc$ at $\NT^{\to}$ and $\NT^{\to\to}$ (\isn{gmd\_V1}, \isn{gmd\_V2}), with value
lemmas for the recursor at the three motives, by
induction on numerals; their proof uses no soundness theorem, which the
test theory \isn{GMD\_Check} checks at build time.  The session is
\isn{GML\_SRI\_Diag}.

The theorem is about one sentence, the totality sentence of the
compiled code of $\dgT$.  The RGA paper's statement about \rga's own
terms is separate, and the two together say this: with the type-layer
table, the host derives the totality sentence of a code that computes
the diagonal function (part~4 of \cref{thm:gmd-nottot};
\cref{thm:gmd-codeval}); \rga\
derives neither that sentence (part~1) nor the totality of
any closed \rga\ term computing
$\dgF$~\cite[\isn{fgw\_D\_not\_tot}]{rga-paper}.  A code that is not
compiled from a term of $\Mc$ is covered by neither statement; the
other terms of $\Mc$ are the subject of \cref{thm:gmd-any}.

\begin{thm}[The machine value at numerals; classical, each value statement a derivation in \rga]
\label{thm:gmd-codeval}
Let $f$ be an element of $\NT \to \NT$ of $\Mc$ in the empty context
(below: a \emph{closed} $f : \NT \to \NT$).  For every numeral
equation $f\,\num m = \num n : \NT$ that $\Mc$ derives, \rga\ derives
that the code of $f$ applied to the numeral code of $m$ has the
machine value $\num n$.  Likewise, for a closed $a$ and a derived
equation $a = \num n : \NT$, \rga\ derives that the code of $a$ has the
value $\num n$.  In particular the code of $\dgT$ at $m$ has the value
$\num{\dgF(m)}$.
\thmnames{\isn{rga.gmd\_codeval\_any}, \isn{rga.gmd\_codeval\_eq\_any}, \isn{rga.gmd\_codeval}}{}
\end{thm}

\noindent
There is one derivation of \rga\ for each instance.  The proof passes
through \cref{thm:grk-codeval-rga} and the invariance of the value
under the calculus's equality, so it uses the host's soundness.  The
theorem relates the equations that $\Mc$ derives at numerals to the
machine values of the compiled code; it is not a general faithfulness
theorem for the compiler, and nothing is said of a code at an argument
that is not a numeral code.

\begin{thm}[Every presentation in $\Mc$; classical]
\label{thm:gmd-any}
Let $f$ be a closed element of $\NT \to \NT$ of $\Mc$ such that $\Mc$
derives $f\,\num m = \num{\dgF(m)} : \NT$ at every numeral $m$.  Then
\rga\ does not derive the totality sentence $\Tot{f}$ of the compiled
code of $f$ from no hypotheses, and $f : \NT \to \NT$ is not a
judgment that $\Mpos$ derives in the empty context; in particular
$\Mpos$ does not derive $\dgT : \NT \to \NT$.  So the quantified
totality theorem of \rga\ for $\Mpos$ (\cref{thm:tk-totall}) does not
extend to $\Mc$: it is not the case that \rga\ derives $\Tot{f}$ for
every closed $f : \NT \to \NT$ of $\Mc$.
\thmnames{\isn{rga.gmd\_not\_tot\_any}, \isn{rga.gmd\_not\_all\_fun}, \isn{rga.gmd\_not\_pos\_any}, \isn{rga.gmd\_not\_pos}}{}
\end{thm}

\noindent
The first clause has the proof of \cref{thm:gmd-nottot}, with $f$ in
place of $\dgT$; the second follows from it by \cref{thm:tk-totall}.
The theorem is stated for terms of $\Mc$ and their compiled codes.  It
has a consequence for $\Mpos$ that is argued and not mechanized: since
a derivation of $\Mpos$ is a derivation of $\Mc$
(\isn{gml\_derP\_der}), $\Mpos$ has no closed element of $\NT \to \NT$
whose derived values are $\dgF$'s.

\paragraph{What the package buys, and where.}  The paper has two kinds
of extension of \rga.  The strict rule-implication at the
type-layer table buys the totality sentences of the whole
universe-free calculus (\cref{thm:grk-total}), one of which \rga\ does
not derive (\cref{thm:gmd-nottot}), and the host stays proof-grounded (\cref{thm:sri-pgh}): its
consistency and its soundness are HOL theorems with no hypothesis.
The set packages buy the translation of every closed theorem of the
coded \zfc\ and the consistency sentence of its checker
(\cref{thm:transl-embed,thm:adopt-con}); their soundness holds under a
model hypothesis (\cref{sec:price}), under which the set calculus is
omega-grounded in the sense of \cref{thm:price-arith}.  At the tag
sets with infinity, number induction and foundation the set calculus
is not proof-grounded (\cref{thm:one-not-pg}); at the other tag sets
with set-level totality or infinity that is argued or predicted, not
proved (\cref{sec:pgfront:argued}).  The paper proves no comparison
between the two kinds.

\subsection{Computability}
\label{sec:rimp:comp}

This subsection asks whether the host's derivability can be listed
and whether it can be decided, in the senses of the common vocabulary
of the appendices: a predicate is \emph{recursively enumerable}
(\isn{renp}; this is the mechanized sense fixed after
\cref{thm:gzf-re}) when it holds exactly at the numbers $x$
for which some $y$ makes a fixed primitive recursive function of $x$
and $y$ nonzero; a set is \emph{recursive} (\isn{recs}) when a
terminating primitive recursive step function decides it.  By Kleene's
normal form theorem these are the usual notions of a recursively
enumerable and of a recursive set; that is a standard fact, not
mechanized here, and both words mean the mechanized definitions
below.  The test case is the halting family.

\begin{defi}[Enumerability, recursiveness and the halting family]
\label{thm:sri-halt}
\isn{diagK} is the diagonal halting set, the indices $x$ at which the
universal machine halts on input $x$.  The \emph{halting family} at $x$
is the \rga\ expression \isn{ofam}~$x$, whose instance at $\tofn n$
says that the machine has not halted on input $x$ after $n$ steps; its
universal \isn{ouniv}~$x = \mathbf A \cdot \isn{ofam}~x$ says that it
never halts, and is classically true exactly at $x \notin \isn{diagK}$.
\thmnames{\isn{renp}, \isn{recs}, \isn{diagK}, \isn{ofam}, \isn{ouniv}}{The halting family also in Appendix~\ref{sec:app-rimp:re}.}
\end{defi}

\begin{defi}[Tables computable on codes]
\label{thm:sri-tabre}
A table is \emph{computable on codes} when membership in its constant
set is primitive recursive at every number, and its arity and
antecedent agree on their domain (at constants of the table and slot
lists of the constant's arity) with primitive recursive functions on
codes.  No computability is assumed of the rank function.
\thmnames{\isn{sri\_tab\_re}}{In full in Appendix~\ref{sec:app-rimp:re}.  The companion paper calls such a table coded~\cite[definition ``Coded table'']{siga-paper}.}
\end{defi}

\noindent
The rank function is left free because the host's step relation never
reads it.  A table computable on codes may have self-mention.

\begin{thm}[Enumerability; classical]
\label{thm:sri-re}
At every table $T$ computable on codes, the step relation of $\rgaRI$ is
primitive recursive on codes, and its derivability is recursively
enumerable: the set of numbers $z$
whose decoded pair, a hypothesis set and a conclusion, is a judgment
that $\rgaRI$ derives.
\thmnames{\isn{n2pr\_rkr\_der}, \isn{rkr\_entails\_re}; also the predicate \isn{renp}}{Proof: Appendix~\ref{sec:app-rimp:re}.  The companion paper states the step check for every extra step with a primitive recursive detector, and enumerability at the fixed-point rule~\cite[lemma ``The step check'' and proposition ``Enumerable theorems, no bivalence'']{siga-paper}.}
\end{thm}

\noindent
\emph{Proof idea.}  A step is decided by \rga's checker, unchanged, by
detectors for the twelve restated rows and number induction, generated
from \rga's (\isn{RKR\_Rows}), and by detectors for the two new rules,
which read a rule-implication's spine through the code functions of the
table;
the generic proof-list layer then gives enumerability: the derivable
judgments are the domain of a primitive recursive step function over
codes of proof lists.\footnote{Codes that decode to no proof list are
  read as default values.}  That derivability is not recursive is
\cref{thm:sri-undec}.

\begin{thm}[A gap at the halting family; classical]
\label{thm:sri-gap}
At every table $T$ computable on codes, at a valued order package
(\cref{def:sri-ord}), there is a non-halting index $x$ at which
$\rgaRI$ derives, from no hypotheses, neither $\isn{ouniv}~x$ nor its
negation, and hence not its bivalence instance, the disjunction of the
two.\footnote{One mechanized statement (\isn{rkr\_halting\_undecided}) gives one index for the
  universal and its negation; another (\isn{rkr\_no\_biv}) gives an index for the
  bivalence instance.  That one index serves for all three is not
  stated as one theorem; it follows from the disjunction property
  (\cref{thm:sri-cons}), as in the proof of \isn{rkr\_no\_biv}: where
  neither the universal nor its negation is derived, the disjunction
  property excludes a derivation of their disjunction.}  The
totality induction rule of \ati\ is not admissible in $\rgaRI$: there is
an instance whose premise $\rgaRI$ derives and whose conclusion it does
not.  The valued package enters because these facts are proved through
soundness; the
enumerability facts of \cref{thm:sri-re} hold at
any package.
\thmnames{\isn{rkr\_halting\_undecided}, \isn{rkr\_ati\_not\_admissible}; also \isn{rkr\_no\_biv}}{Proof: Appendix~\ref{sec:app-rimp:gap}.  The companion paper states the gap at the fixed-point rule~\cite[proposition ``Enumerable theorems, no bivalence'']{siga-paper}; the generic fact of its development (\isn{sri\_sound.sgm\_halting\_undecided\_re}) is for every sound host at which the indices of the derived universals of the halting family are recursively enumerable.}
\end{thm}

\noindent
In standard terms, the first statement is a form of G\"odel's first
incompleteness theorem for $\rgaRI$, proved by the halting-set
argument: a sentence that the host neither derives nor refutes exists
because the set of non-halting indices is not recursively enumerable.

\emph{Proof idea.}  The abstract theorem behind
\isn{gcalc\_ati.ati\_cert\_unsound} (\cref{sec:pgfront:ati}) is
\isn{cert\_sem\_gap}.  It is about a semantics with four properties:
a true universal has a certificate; a false universal has a false
instance; a false instance of the family lies at a halting index; and
the certificates at the halting family are covered by a recursively
enumerable set of non-halting indices.  Such a semantics leaves some
universal of the family with no value at a non-halting index;
otherwise the non-halting set would be recursively enumerable.  Here truth is
derivability and falsity refutability.  The witness fact of
\cref{thm:sri-cons} gives a refuted universal a refuted instance.  A
refuted instance lies at a halting index, since at a non-halting index
\rga\ derives the instance and the host is consistent.  A derived
universal of the family lies at a non-halting index, since at a
halting index \rga\ refutes the universal and the host is consistent.  \Cref{thm:sri-re} makes the
set of indices of derived universals recursively enumerable.  The disjunction property turns ``neither derivable''
into the missing bivalence instance.  The premise of \ati\ at that index
is an \rga\ theorem, embedded in the host, and its conclusion is the
missing bivalence instance.  The consistency used is that of
\cref{thm:sri-cons}, which comes from soundness for the extended
certificate evaluation.  \rga's evaluation enters through \rga's
soundness and completeness for its own evaluation.  The test theory
\isn{RKR\_Check} checks at build time that these theorems do not rest
on omega-soundness; Appendix~\ref{sec:app-rimp:gap} says what it
tests.

The argument is not specific to the rule-implication.  The abstract
theorem applies to every consistent host containing \rga's theorems
whose derivability is recursively enumerable and
which has the witness fact for refuted universals and the disjunction
property; \iga's instance is \isn{gi\_halting\_undecided}~\cite{iga-paper}.

\paragraph{Every table without self-mention at once.}  One more table
removes the computability assumption, for the tables without
self-mention.  The \emph{universal table} has a constant
for every code of at least $1000$; the code is read as a template
term, an arity, a rank and a tag, and the antecedent at a slot list
is the template with the slots substituted when the code is good, and
$0 = \Sx\,0$ otherwise (\isn{rku\_tab}).  A code is good only if every
constant of its template has a lower rank, so the universal table is
itself without self-mention.

\begin{thm}[The universal table; classical]
\label{thm:sri-univ}
The universal table is a table without self-mention, hence a table, and
it is computable on codes, at every order
package with closed, well-formed comparisons (\cref{thm:sri-tab-lv}).
\thmnames{\isn{rku\_tab\_lv}, \isn{rku\_tab\_re}}{Proof: Appendix~\ref{sec:app-rimp:univ}.  The companion paper uses the same table~\cite[subsection ``One table for all'']{siga-paper}.}
\end{thm}

\begin{thm}[One index for every table without self-mention; classical]
\label{thm:sri-noati}
There is one non-halting index $x$ such that, for every table $T$
without self-mention,
$\rgaRI$ derives from no hypotheses neither
\isn{ouniv}~$x$ nor its negation, nor its bivalence
instance.\footnote{As in \cref{thm:sri-gap}: the first two are in one
  mechanized statement and the bivalence instance in another; that
  one index serves for the three is not stated as one theorem, and
  follows from the disjunction property (\cref{thm:sri-cons}).}  At every table $T$
without self-mention, the
totality induction rule is not
admissible in $\rgaRI$.
\thmnames{\isn{sri\_no\_ati\_uniform}, \isn{sri\_ati\_not\_admissible}; also \isn{sri\_halting\_undecided\_uniform}}{Proof: Appendix~\ref{sec:app-rimp:univ}.}
\end{thm}

\noindent
\emph{Proof idea.}  Every table without self-mention renames into the
universal one: a
renaming of its constants, by primitive recursion on the rank,
commutes with the antecedents, and a forward simulation by induction on
the proof list carries every derivation of $\rgaRI$ to a
derivation at the universal table, fixing \rga's formulas.  The index
is the one that \cref{thm:sri-gap} gives at the universal table; it is
chosen before the quantifier over tables, and neither computability of
the table nor injectivity of the renaming is used.  The
uniformity over tables comes from one fact: the theorems in \rga's
language of the host at every table without self-mention lie among
those of the universal host,
which is a single consistent host whose derivability is recursively
enumerable.

The restriction comes from the renaming, not from the gap.  The
renaming of a constant is defined from the renamed template of its
antecedent, by recursion on the rank, and the proof that the renamed
constant carries that template uses that the template mentions
constants of lower rank only.  Whether the universal
table can be extended so that tables with self-mention rename into it,
and hence whether the uniformity theorem extends to such tables, is
open.  A table with self-mention that is computable on codes has
the gap by \cref{thm:sri-gap}, with an index that depends on the
table.

\begin{thm}[At the type-layer table: an underived bivalence instance, and totality induction is not admissible; classical]
\label{thm:grk-noati}
$\rgaRIM$ does not derive the bivalence instance of the halting
family's universal at some non-halting index, and the totality
induction rule is not admissible in this host.
\thmnames{\isn{grk\_no\_ati}, \isn{grk\_ati\_not\_admissible}}{Proof: Appendix~\ref{sec:app-rimp:univ}.}
\end{thm}

\noindent
These instances use only that the theorems of $\rgaRIM$ in \rga's
language lie among those of the universal table's host.

\paragraph{The direct route.}  The type-layer table is itself
computable on codes, with nothing changed in its definition.

\begin{thm}[The type-layer table is computable on codes; classical]
\label{thm:grk-re}
The type-layer table is computable on codes.  Hence the step relation
of $\rgaRIM$ is primitive recursive on codes, and the host's derivability
is recursively enumerable and not recursive.
\thmnames{\isn{grk\_tab\_re}, \isn{grk\_re\_not\_recs}; also the predicate \isn{renp}}{Proof: Appendix~\ref{sec:app-rimp:direct}.}
\end{thm}

\noindent
The three obligations of \cref{thm:sri-tabre} are discharged as
follows.  Membership in the constant set is proved primitive recursive
at every number, by a round-trip test: decode the datum, re-encode it,
compare (the decoder also accepts codes that are not encodings, hence
the test).  Arity and antecedent agree on their domain with code
functions proved primitive recursive;
Appendix~\ref{sec:app-rimp:direct} constructs them.  This route avoids
the simulation and the universal table's instance.  Non-recursiveness
comes from the next theorem.

\begin{thm}[Derivability is not recursive; classical]
\label{thm:sri-undec}
In every host sound for the extended certificate evaluation, an index
$x$ lies in the diagonal halting set exactly when the host derives
$\neg\,\isn{ouniv}~x$ from no hypotheses; hence the set of numbers
whose decoding the host derives from no hypotheses is not recursive.
In particular this holds for $\rgaRI$ at every table $T$, and for
$\rgaRIM$.  The statement for $\rgaRI$ is for a table at a valued
package (\cref{def:sri-ord}).
\thmnames{\isn{rkr\_diagK\_iff}, \isn{rkr\_not\_recs}}{Proof: Appendix~\ref{sec:app-rimp:undec}.}
\end{thm}

\noindent
\emph{Proof idea.}  A many-one reduction.  If $x$ halts, \rga\ refutes
an instance of the family, so \rga, and with it the host, derives $\neg
\isn{ouniv}~x$.  Conversely, a derived $\neg\isn{ouniv}~x$ has a refuted
numeral instance by the witness fact, and the host's consistency rules
out a refuted instance at a non-halting $x$.  The reduction is
primitive recursive on codes, and the diagonal halting set is not
recursive.  The proof goes through the host's soundness, which gives
the witness fact and consistency, and uses no enumerability of host
derivability.  The next
theorem reaches non-recursiveness from two hypotheses only: containing
\rga's theorems, and never containing a sentence together with its
negation.

\begin{thm}[Non-recursiveness for sets containing \rga's theorems and no contradictory pair; classical]
\label{thm:rga-rosser}
\rga's theorems are the expressions it derives from no hypotheses.
\begin{enumerate}
\item Any set of sentences of \rga's language that contains every
  sentence \rga derives and no sentence together with its negation has
  a non-recursive set of codes.
\item In schema form: let $\mathit{Ent}$ be a predicate on
  expressions (Isabelle's type of expressions, which also contains the
  hosts' extension constants), well formed or not, that holds of every expression $c$
  with $\emptyset \vdash_{\rga} c$ and never holds of
  both $c$ and $\neg c$.  Then the set $\{\quo{c} \mid
  \mathit{Ent}(c)\}$ of codes is not recursive.
\item In particular the set of codes of \rga's theorems from no
  hypotheses, $\{\quo{c} \mid \emptyset \vdash_{\rga} c\}$, is not
  recursive.
\end{enumerate}
\thmnames{\isn{rga.rga\_rosser\_nonrec}, \isn{rga.rga\_rosser\_nonrec\_ent}; also \isn{rga.rga\_thm\_nonrec}}{Proof: Appendix~\ref{sec:app-rimp:rosser}.}
\end{thm}

\noindent
In standard terms, part~1 is a form of the essential undecidability
of \rga\ in the sense of Tarski, Mostowski and
Robinson~\cite{tarski53undecidable}: every consistent extension of
\rga's theorems is undecidable, where an extension is here any set of
sentences, closed under rules or not.\footnote{Part~1 is the headline
  \isn{rga\_rosser\_nonrec} together with the two derivations
  \isn{rsx\_T\_A} and \isn{rsx\_T\_B} of the proof idea.  In the
  headline, the hypothesis that no sentence is held together with its
  negation ranges over all expressions, and a set of sentences meets
  it; the search sentence $T_x$ is well formed (\isn{rsx\_wft\_T}) and
  closed (\isn{rsx\_closed\_T}), so it is a sentence, and the
  containment hypothesis of part~1 applies to it.  The development also
  states the schema with its containment hypothesis restricted to
  closed well-formed theorems, the form of part~1 for a predicate
  (\isn{rga\_rosser\_nonrec\_ent\_closed}).}
The RGA paper states and proves the result in this form, in its
subsection ``Theorems Are Not Recursive''~\cite{rga-paper}.

\emph{Proof idea.}  The proof rests on a
recursively inseparable pair of halting sets: $A$, the indices $x$ at
which the diagonal computation halts with result $0$, and $B$, those
at which it halts with result $1$.  No recursive set contains $A$ and
is disjoint from $B$ (\isn{ros\_insep}, recursion theory only).  For
each $x$, a closed search sentence $T_x$ of \rga's language runs the
compiled universal step function on the diagonal pair stage by stage,
and is true at the first stage that shows result $0$ and false at the
first stage that shows result $1$, in the style of Rosser's
sentence~\cite{rosser36extensions}.
\rga derives $T_x$ for every $x \in A$ and $\neg T_x$ for every $x \in
B$ (\isn{rga.rsx\_T\_A}, \isn{rga.rsx\_T\_B}): one HOL induction per
side on the distance to the halting stage (\isn{rsx\_true},
\isn{rsx\_false}) evaluates the sentence in \rga's
evaluation semantics, and \rga's completeness for its evaluation
(\isn{rga\_open\_iff}, whose proof uses \rga's soundness and
completeness for that semantics) turns the evaluation into a
derivation.

The map $x \mapsto \quo{T_x}$ is primitive recursive.  A
recursive set $S$ of codes as in part~1 would then give the recursive set
$\{x \mid \quo{T_x} \in S\}$, which contains $A$ and, since $S$ holds
no sentence together with its negation, is disjoint from $B$.  The
proof uses no soundness of the predicate, no witness property and no
enumerability; part~3 adds \rga's consistency
(\isn{rga\_consistent}).  The test theory \isn{RGA\_Rosser\_Check}
checks these dependencies at build time, fact by fact
(Appendix~\ref{sec:app-rimp:rosser}).

\Cref{thm:sri-undec} reached the hosts' non-recursiveness through
their soundness and the witness fact.  The schema gives a second
route: a host sound for the extended certificate evaluation derives
\rga's theorems and never derives an expression together with its
negation, so part~2 of \cref{thm:rga-rosser} applies to it.

\begin{thm}[The schema at the hosts; classical]
\label{thm:sri-rosser}
In every host sound for the extended certificate evaluation, the set
of codes of the expressions that the host derives from no hypotheses
is not recursive.  In particular this holds for $\rgaRI$ at every
table $T$, at the universal table of \cref{thm:sri-univ}, and for
$\rgaRIM$; the statement for $\rgaRI$ has the premise that the order
package is valued (\cref{def:sri-ord}).
\thmnames{\isn{rkr\_rosser\_not\_recs}, \isn{grk\_rosser\_not\_recs}}{Proof: Appendix~\ref{sec:app-rimp:rosser}.}
\end{thm}

\noindent
The proof is part~2 of \cref{thm:rga-rosser} at the predicate ``the
host derives $c$ from no hypotheses''.  Its first hypothesis is the
host's containment of \rga's derivations (\isn{sri\_embed}), and its
second is the host's consistency in the form that it never derives an
expression together with its negation (\isn{sri\_no\_contra},
\cref{thm:sri-cons}), which comes from the host's soundness.  The
route uses no enumerability of host derivability, no witness fact of
the host and no reduction from the halting family; \rga's own
soundness and completeness enter through the schema.  The result is a
second proof, by a different route, of the non-recursiveness of
\cref{thm:sri-undec}, for a slightly different set: \cref{thm:sri-undec}
is about the set of numbers whose decoding the
host derives, and this theorem is about the set of codes of the
expressions it derives.\footnote{The two sets differ only on numbers that are
  no code of an expression; either statement gives the other once the
  set of codes of expressions is known to be recursive, which is not
  mechanized.}

\paragraph{Narrow separations.}

\begin{thm}[What \oga\ and \ati\ derive and $\rgaRIM$ does not; classical]
\label{thm:grk-sep}
At some non-halting index $x$, $\rgaRIM$ does not derive the bivalence
instance of \isn{ouniv}~$x$, a classically true sentence
of \rga's language, while \oga\ derives it; and every calculus
with \rga's rules and \ati\ derives the bivalence instance at such an index.
\thmnames{\isn{grk\_vs\_oga}, \isn{grk\_vs\_ati}}{Proof: Appendix~\ref{sec:app-rimp:univ}.}
\end{thm}

\noindent
The separations are narrow: the theorems of $\rgaRIM$ are not closed
under \ati.  They are also generic: the gap behind them holds in
every host that meets the conditions listed after \cref{thm:sri-gap},
so the same kind of index separates \oga\ from every such host and
from \rga\ itself (not stated as one theorem for \rga: the gap is part
of \cref{thm:pf-hc}, and follows from \isn{gi\_halting\_undecided}
because \rga's derivations are \iga's, \isn{pg\_iga\_embed}; \oga\
derives the bivalence instance at every index, \isn{ofam\_decided}).
So the
separations measure no property of the rule-implication and are no
comparison of strength: they do not show that \oga\
contains $\rgaRIM$, even on \rga's language.

\paragraph{The reading in the universal host.}  The calculus is also
read in the universal table's host, at the former given by the
renamed constants of the type-layer table.

\begin{thm}[The reading at the universal table; classical, each relation instance a derivation in the universal table's host]
\label{thm:grk-univread}
Every judgment derivable in $\Mc$ over a context valid in $\Mc$ holds in
the reading in the host at the universal table.
\thmnames{\isn{rku\_soundT}}{Proof: Appendix~\ref{sec:app-rimp:univ}.}
\end{thm}

\noindent
The theorem reads the calculus in the universal host, whose
derivability with no extra step is proved recursively enumerable
(\isn{renp}), and which is sound for the extended
certificate evaluation and consistent.  It says nothing about
$\rgaRIM$, for which \cref{thm:grk-re} is the enumerability result.

\subsection{What is not proved}
\label{sec:rimp:limits}

The limits are listed in the order of the section: the package, the
reading, the price, computability.
\begin{itemize}
\item \emph{Order packages.}  The general order package (\cref{def:sri-ord}) has no
  application in this paper: nothing is claimed about hosts at other
  packages beyond the general statements stated with the package as a
  parameter, and no gain in strength is claimed from the
  generalization.
\item \emph{Tables with self-mention.}  No table with self-mention is constructed in this paper; the
  companion paper constructs such tables, with a level slot and
  guarded self-mention~\cite[theorem ``The consolidated table'',
  \isn{rga.sc\_tab}, \isn{rga.sc\_sound}; subsections ``One table for
  all'' and ``One table with a level slot and a bound'']{siga-paper}.
  The
  host's soundness, completeness and their consequences are proved at
  every table, but the uniformity theorem (\cref{thm:sri-noati}) is
  proved for tables without self-mention only; its extension to the
  other tables is the open question stated after that theorem.
\item \emph{Extra steps.}  Soundness and completeness, their consequences, the
  certificate interface and non-recursiveness are proved for every
  host sound for the extended certificate evaluation, so they hold also
  when the host has an extra step, provided that step preserves the
  soundness invariant of \cref{thm:sri-sound}.  Enumerability, the gap
  at the halting family, the uniformity theorem (\cref{thm:sri-noati}) and the instances at the
  concrete tables are proved only for the host with no extra step.
\item \emph{One instance from another.}  No theorem derives the third
  instance of the reading at codes from the first two.  The
  three instances share the relation formulas of \cref{sec:tcodes}, with the
  former as a parameter, and two value statements are identical
  propositions (\cref{thm:grk-codeval-rga,thm:grk-con}); the hosts and
  the formers differ.
\item \emph{Universes at codes.}  There is no universe at codes in this host.  No construction is
  proposed, no failing obligation is identified, and nothing is claimed
  either way.
\item \emph{Decidability.}  Nothing is claimed about the decidability of type checking for
  the calculus, nor about the enumerability of the calculus itself:
  its derivability is not a set of finite objects, since its
  morphism judgments carry substitutions, functions on all variable
  indices.  Nothing is claimed about the
  decidability of the evaluation.
\item \emph{Conservativity and bounds.}  The host at the type-layer table is not conservative over \rga\
  for \rga's language (\cref{thm:gmd-nottot}).  Beyond that theorem, no
  $\Pi_1$-conservativity over \rga\ and no upper bound is claimed for
  this host, and no theorem says
  which sentences of \rga's language
  the host adds beyond the totality sentences of \cref{thm:grk-total}.
\item \emph{The functions of the type-layer table.}  The rank function and the total antecedent function of the
  type-layer table are expected to be primitive recursive; that is a
  prediction, not proved and not used (computability on codes, the
  property that \cref{thm:sri-pgh} uses, is proved:
  \cref{thm:grk-re}).
\item \emph{Second incompleteness.}  G\"odel's second incompleteness theorem is not mechanized for
  the host with no extra step.  The companion paper mechanizes it for
  the hosts with the fixed-point rule~\cite[theorem ``Second
  incompleteness at finite tables'',
  \isn{sri\_tab\_re.hg2\_goedel2\_fin}]{siga-paper}.
\end{itemize}

\section{What Stays Proof-Grounded: the Frontier}
\label{sec:pgfront}

Every package so far has a price, and for most of them the price is
paid in the host: the consistency or value result rests on a model
hypothesis about sets, on arithmetic totality, or on omega-soundness.
This section asks which packages can be had without leaving
proof-grounded territory, and where the boundary runs.  Its main
mechanized facts are that the host of \cref{sec:rimp} stays
proof-grounded (\cref{thm:sri-pgh}), that the type calculus without
the natural numbers is read in every calculus with \rga's rules
(\cref{thm:pf-fin}), that Curry's argument excludes the
unrestricted rule-implication (\cref{thm:pf-curry}), and that the set
calculus with infinity, number induction and foundation, and so
\hga\ (\cref{thm:one}), contains \oga's derivations and is not
proof-grounded (\cref{thm:gzf-ati,thm:one-oga,thm:one-not-pg}); nor
is \oga\ itself (\cref{thm:oga-not-pg}).

As in \cref{sec:base:cat}, a system is proof-grounded when its
theorems are recursively enumerable and are exactly the formulas true
in its certificate evaluation, in which a universal is true only when
the system derives the certificate and every numeral instance is true.
\rga and \iga are
proof-grounded (classical; \cref{sec:base:cat} names the facts).  The soundness half
alone, in its rule-by-rule form (the locale \isn{gsem\_sound}), has,
among others, three consequences, which are HOL theorems about every instance of the
locale: the \emph{disjunction property} (a
derived disjunction has a derived disjunct), the \emph{witness
property} for refuted universals (a refuted universal has a refuted
numeral instance), and the absence of \emph{fictions}, sentences that
the system decides without deriving or refuting them.  \oga, which
adds \ati to \rga, is no instance of that locale
(\isn{ex\_oga\_not\_gsem\_sound}; classical).  Neither \oga\ nor the
set calculus at a tag set with infinity, number induction and
foundation has a certificate evaluation over its own derivations that
makes all of its theorems true
(\cref{thm:oga-not-pg,thm:one-not-pg}; classical, with no model or
consistency hypothesis).  At the other tag sets with infinity the set calculus is
not known to have one (\cref{sec:pgfront:argued}).

The host of \cref{sec:rimp}, \rga\
extended by the strict rule-implication at a table $T$, written
$\rgaRI$, is proof-grounded at every table computable on codes
(\cref{thm:sri-pgh}; classical), with the
disjunction and witness properties by theorems of its own
(\cref{thm:sri-cons}).  So the strict rule-implication is a package on
the proof-grounded side of the frontier, and it is not free there
either: at the type-layer table the host derives a sentence of \rga's
language that \rga\ does not derive (\cref{thm:gmd-nottot}).

The section separates four kinds of statement: mechanized HOL facts
(classical), mechanized exclusions (classical), arguments and predictions
with what is mechanized of each, and open problems.

\subsection{Mechanized: positive facts}
\label{sec:pgfront:landed}

\paragraph{Sets without infinity.}  In every calculus with \rga's
rules, the hereditarily finite sets, coded as numbers, satisfy every
package of the set interface except infinity and set-level totality:
extensionality, the empty set, pairing, union, power set, separation
and replacement at decided side conditions, the bounded rule,
conversion, foundation as a rule, and choice at decided bodies $f$, from a
derivation of $\sex x.\, f\,x$, each instance a derivation in that
calculus (classical;
the sets paper's section ``The hereditarily finite sets at every
system''~\cite{gset-paper}).  The set calculus at every tag set
without infinity, set-level totality and set-valued recursion is
interpreted, in one direction, in every such calculus at the
hereditarily finite sets (\cref{sec:price}).  The translation may
identify distinct expressions of the set calculus and has no
faithfulness direction, so it gives the consistency of those set
calculi relative to the host's and no disjunction property for the
set calculus itself.

\paragraph{The type calculus without the natural numbers.}  The same
hereditarily finite sets carry the reading of \cref{sec:tsets}.

\begin{thm}[The interface at the hereditarily finite sets; classical]
\label{thm:pf-pib}
In every calculus with \rga's rules, the nine packages of the interface
for the calculus without the natural numbers (\cref{sec:tsets:sets})
hold at the hereditarily finite codes: sethood is being a number, set
equality is the equation of codes, membership is the coded membership
of the hereditarily finite sets, and the set quantifier is the
calculus's universal over the numbers.
\thmnames{\isn{gpg\_pib\_hf}}{}
\end{thm}

\begin{thm}[Reading $\Mfin$ in every calculus with \rga's rules; classical, each conclusion a derivation in the host]
\label{thm:pf-fin}
Let the host be any calculus with \rga's rules, for instance \rga or
\iga.  If $\Mfin$ derives the closed judgment $a : A$, the host derives
at the empty context that the translation of $A$ is a hereditarily
finite set and that the translation of $a$ is a member of it.  If
$\Mfin$ derives the closed equation $a = b : A$, the host derives the
equation of the two translations.  If $\Mfin$ derives
$\FinEl{2}{0} = \FinEl{2}{1} : \Fin{2}$, the host derives $0 = 1$.
\thmnames{\isn{gpg\_fin\_El\_hf}, \isn{gpg\_fin\_ElEq\_hf}, \isn{gpg\_fin\_neq\_hf}}{}
\end{thm}

\noindent
No guard restricts the domains of products here, but every type of
$\Mfin$ is finite: it is built from the finite types by $\Pi$,
$\Sigma$, $+$ and identity, and its translation is a hereditarily
finite set.  So the reading covers products over arbitrary finite
domains, function-typed ones included, such as $(\Fin{2} \to \Fin{2})
\to \Fin{2}$ and its element $\lambda f.\, f\,\FinEl{2}{0}$
(\isn{gpg\_ex\_A2\_read}).  Every hypothesis of a product is decided,
because the bounded rule holds at finite sets.  No arithmetic
totality, no omega-soundness and no model hypothesis enters the
readings or the discrimination test.  The consequence that $\Mfin$
does not derive the equation of the two elements, through \rga's
consistency (\isn{gpg\_fin\_neq\_rga}), repeats \cref{thm:ts-fin} by a
second route.\footnote{The same instance of the interface also carries
a reading of the universe calculus without the natural numbers.  It is
vacuous at the hereditarily finite sets (\cref{sec:tsets:univ}) and is
not used.}

\paragraph{The positive-domain sub-calculus at codes.}  The reading
of \cref{sec:tcodes:rga} is a reading in \rga: every judgment of
$\Mpos$ over a valid context holds as a family of \rga derivations
(\cref{thm:tk-soundP}), with no arithmetic totality in its cone.
Here it is the host, \rga, that is proof-grounded; the calculus it
reads is only the positive-domain sub-calculus.

\paragraph{Adoption.}  Adoption is the reflection rule of the G\"odel
paper~\cite{goedel-paper}: from a derivation, in the system, of a
premise saying that a closed formula $u$ holds at every numeral
according to the checker of the base system, conclude the universal
of $u$.
\rgaP is \rga with adoption keyed to \rga's checker, and \igaP is \iga
(with its ground induction) with adoption keyed to \iga's checker.

\begin{thm}[The adoption systems satisfy the rule-by-rule form of soundness; classical]
\label{thm:pf-adopt}
\rga with its adoption rule, and \iga with ground induction and its
adoption rule, are sound for the certificate semantics over their own
derivations, as instances of the locale \isn{gsem\_sound}: the extra
steps are adoption for \rgaP, and ground
induction and adoption for \igaP.
\isastmt{pgf-adr-gsem-sound}
\isastmt{pgf-adi-gsem-sound}
\isalegend{\isn{gsem\_sound}, at a step relation and its extra step, is the rule-by-rule form of soundness (\cref{sec:base:cat}); \isn{adr\_derives} and \isn{adi\_derives} are the step relations of \rgaP and \igaP, \isn{adr\_step} and \isn{adi\_step} the adoption steps, and \isn{gfixStep} ground induction.}
\thmnames{\isn{pgf\_adr\_gsem\_sound}, \isn{pgf\_adi\_gsem\_sound}}{Proof: Appendix~\ref{sec:app-codes:front} (\cref{lem:app-codes:adr,lem:app-codes:adi}).}
\end{thm}

\noindent
The adoption step's case is the substance.  The premise is closed, so
it is true in the system's own semantics.  Its certificate is a
derivation of its matrix at a free variable, from which universal
introduction, adoption at the empty context and universal elimination
build a derivation of $u \cdot v_0$ from $v_0\,\jnat$ in the adoption system,
the certificate the semantics asks for at the universal.  The
instances come from the premise's omega-truth, through omega
reflection, \rga's completeness at closed sentences and the
genuineness of the checker's verdicts, which give an \rga derivation
of each instance; \rga's soundness for its own certificate semantics
(\isn{pg\_rga\_gsem\_sound}) makes the instance true there, and a
certificate over \rga's step relation is one over the larger step
relation.  These
semantic facts about \rga and its checker are in the theorem's cone;
the omega-soundness of the adoption system itself is not used.

The theorem gives the soundness half of proof-groundedness.  The
locale's generic completeness theorem gives the other half: each
adoption system derives from no hypotheses exactly the well-formed
formulas true in its certificate evaluation
(\isn{pgf\_adr\_open\_iff}, \isn{pgf\_adi\_open\_iff}; classical).
And the step relation of each adoption system is primitive recursive
on codes, so its derivable judgments, and in particular its theorems,
are recursively enumerable (\isn{pgf\_adr\_entails\_re},
\isn{pgf\_adi\_entails\_re}; classical).\footnote{The adoption rule's
  premise ranges over all index trees, and the step check does not
  search them: the compiled index sits at a fixed position of the
  cited premise, and whether a term is the compiled form of some index
  is primitive recursive on codes (\isn{pgf\_isCmp\_iff},
  \isn{n2pr\_pgfIsCmpI}).  The further names: the generic completeness
  is \isn{gs\_complete\_open}, with the locale's theorem
  \isn{gs\_open\_iff}; the step relations are primitive recursive by
  \isn{pgf\_n2pr\_adr\_derives} and \isn{pgf\_n2pr\_adi\_derives}; the
  theorems are enumerable (\isn{renp}) by \isn{pgf\_adr\_thms\_re} and
  \isn{pgf\_adi\_thms\_re}.  In the form of the companion paper's
  definition, with the primitive recursive step check, the defining
  conditions of \isn{rga.sgm\_pg0} written out are
  \isn{pgf\_adr\_pg0\_parts} and \isn{pgf\_adi\_pg0\_parts}.}
So both adoption systems are proof-grounded, which the corollary
states with the consequences of the soundness half: the certificate
evaluation is each system's own, with derivations of that system as
certificates.

\begin{cor}[Proof-groundedness, disjunction, witnesses, no fiction; classical]
\label{cor:pf-adopt}
\rgaP and \igaP are proof-grounded in the sense of
\cref{sec:base:cat}.  They have the disjunction property and the
witness property for refuted universals, and neither has a fiction.
\thmnames{\isn{pgf\_adr\_pg\_re}, \isn{pgf\_adi\_pg\_re}; \isn{pgf\_adr\_disj\_prop}, \isn{pgf\_adr\_not\_all\_witness}, \isn{pgf\_adr\_no\_fict}, and their twins \isn{pgf\_adi\_*}}{Proof: Appendix~\ref{sec:app-codes:front}.}
\end{cor}

\noindent
As for every system with enumerable theorems that is sound in the
rule-by-rule form, at some index outside the diagonal halting set
neither adoption system derives that the never-halts universal is
decided (\isn{pgf\_adr\_halting\_undecided},
\isn{pgf\_adi\_halting\_undecided}; classical).

The adoption systems derive consistency sentences that their bases do
not.  These facts are mechanized separately, in the G\"odel
paper~\cite{goedel-paper}, as is the fact that \iga does not derive
the consistency sentence of \iga (\isn{gi\_goedel2\_ConIGA};
classical).

\begin{thm}[Adoption and consistency sentences; classical, the positive conjuncts derivations in the adoption system]
\label{thm:pf-adopt-sep}
\rga does not derive its consistency sentence, \rgaP derives it,
contains \rga, and does not derive $0 = 1$.  \igaP derives the
consistency sentences of \iga and of \rga, contains \rga and \iga,
and does not derive $0 = 1$.
\thmnames{\isn{adr\_separation}, \isn{adi\_ConIGA}, \isn{adi\_ConRGA}, \isn{adi\_separation\_RGA}}{}
\end{thm}

\noindent
Set side by side with \cref{thm:pf-adopt}, these say that a system
can be sound for the certificate semantics over its own derivations,
in the rule-by-rule form, and derive the consistency sentence of \iga:
\igaP is one.

\paragraph{Membership between two elements of the core, undecided.}
The sets paper's hereditarily enumerated core $\HC$ is a collection of
codes of the applicative machine, each of which enumerates its
members~\cite[section ``The internal transitive core'']{gset-paper};
$y \hcin c$ is the $\Sigma_1$ relation that the code $c$ enumerates
$y$, and $\emptyset_{\HC}$ is the core's empty set.  At an index $x$,
the \emph{never-halts universal} $\mathbf A \cdot o_x$ (the universal
\isn{ouniv}~$x$ of \cref{thm:sri-halt}) says that the
diagonal computation at $\langle x, x\rangle$ has not halted by any
step $n$.  The explicit code $C(x)$ (Isabelle: \isn{pgfC2}) is a
composition code that enumerates $\emptyset_{\HC}$ exactly at the
steps by which that computation has halted.

\begin{thm}[A membership that is not derived decided, between two elements of the core; classical]
\label{thm:pf-hc}
Let a calculus have \rga's rules.  At every well-formed context and
every number $x$, it derives that $C(\num{x})$ is in $\HC$, and it
derives that $\emptyset_{\HC} \hcin C(\num{x})$ is decided exactly
when it derives that the never-halts universal at $x$ is decided.
Hence wherever the calculus does not derive, from no hypotheses, that
never-halts universal decided, membership between the two elements $\emptyset_{\HC}$ and
$C(\num{x})$ of the core is undecided: the calculus derives that both
are in $\HC$ and does not derive, from no hypotheses, the membership
decided.  In \rga and
in \iga this happens at some index $x$ outside the diagonal halting
set, and neither system derives that the membership is decided at
every index.
\thmnames{\isn{pgf2\_in\_HC}, \isn{pgf2\_mem\_B\_iff}, \isn{pgf2\_hcMem\_undecided}, \isn{pgf2\_rga\_hcMem\_undecided}, \isn{pgf2\_iga\_hcMem\_undecided}}{Proof: Appendix~\ref{sec:app-codes:front} (\cref{lem:app-codes:hcB,lem:app-codes:hcund}).}
\end{thm}

\noindent
The membership in the core, the decidedness equivalence and the
generic undecidedness use \rga's completeness at closed sentences for
the numeral evaluation of the codes, and no arithmetic totality, no
soundness and no consistency theorem.  The instances rest in addition on \iga's
soundness for the certificate semantics (\isn{gi\_gsem\_sound}),
through the undecidedness of the never-halts universal in \iga
(\isn{gi\_halting\_undecided}), which passes to \rga because \rga's
derivations are \iga's; that \rga does not derive the membership
decided at every index uses \rga's soundness for the certificate
semantics (\isn{pg\_rga\_gsem\_sound}).\footnote{A simpler code family
of the same theory (\isn{pgf\_mem\_B\_iff}) enumerates the number $0$,
not the core's empty set, and is not shown to lie in the core.}

\subsection{Mechanized: an exclusion}
\label{sec:pgfront:curry}

The implication of \rga has an introduction rule that asks its
hypothesis to be decided~\cite{rga-paper}.  An implication without
that side condition, the \emph{unrestricted rule-implication}, would
read products over undecided domains directly.  Curry's
paradox~\cite{curry42inconsistency} excludes it.

\begin{thm}[Curry: a former with unrestricted introduction derives $0 = 1$; classical]
\label{thm:pf-curry}
Let a calculus with \rga's rules have a binary former $\rimp$ that is
well formed exactly when its arguments are, commutes with
substitution, satisfies modus ponens, and has the introduction rule
``from $a, \Gamma \vdash b$ with $a$ well formed, infer $\Gamma \vdash a
\rimp b$'' with no further premise.  Then the calculus derives $0 = 1$.
\rga's own implication meets every one of these assumptions except
introduction, in every calculus with \rga's rules.  So no such former
exists over \rga.
\thmnames{\isn{gpg\_curry}, \isn{gpg\_rimp\_core\_imp}, \isn{gpg\_rimp\_not\_rga}}{Proof: Appendix~\ref{sec:app-codes:front} (\cref{lem:app-codes:curry,lem:app-codes:rimpcore}).}
\end{thm}

\noindent
The fixed point is a term $\varphi$ two head steps from $\varphi \rimp
(0 = 1)$, built from \rga's untyped syntax.  The argument uses only
the hypothesis rule, the two conversion rules and the two rules of
$\rimp$; no consistency, soundness or model fact enters, except
\rga's consistency in the last clause.

\rga's own implication escapes because its introduction rule asks for
a decided hypothesis, and at the Curry fixed point that premise is
exactly what fails.  The decidedness
side condition plays the role of the illative restriction: Czajka's
illative systems
ask the domain of a restricted quantifier to be a
proposition~\cite{czajka15semantic}.

The strict rule-implication (\sri) of \cref{sec:rimp} restricts
introduction differently.  Its introduction rule has no decidedness
premise; it asks the former's slots to be numbers.  Its table gives
each constant a rank and limits the constants that an antecedent may
mention (the table condition of \cref{def:sri-tab}).
Each restriction has a control in \cref{sec:rimp}: the Curry fixed point of that
former has no value, so the
introduction rule cannot fire at it (\cref{thm:sri-curry}), and
one-constant data that fail the table condition derive
$0 = 1$ (\cref{thm:sri-bad}).

\subsection{Mechanized: arithmetic totality in the set calculus, the derivations of \texorpdfstring{\oga}{OGA}, and two further exclusions}
\label{sec:pgfront:ati}

The earlier system \oga\ has arithmetic totality as a rule: \ati\
(\cref{sec:base:gcalc}) is the one rule that \oga\ adds to \rga, and
the proof that \oga\ is not proof-grounded uses that rule
(\cref{sec:base:cat}; \cref{thm:oga-not-pg} below).  The set calculus
has no such rule, at any tag
set.  This subsection shows that the set calculus has the rule all the
same once it has infinity and its two induction packages: there
arithmetic totality is a derived rule, obtained from the infinite set,
number induction and foundation (\cref{thm:gzf-ati}).  Two consequences follow for the set calculus at
these tag sets, and so for \hga\ (\cref{thm:one}).  It
derives whatever \oga\ derives (\cref{thm:one-oga}).  And it is not
proof-grounded, by a theorem with no model hypothesis
(\cref{thm:one-not-pg}).

\begin{thm}[Arithmetic totality is a derived rule of the set calculus; classical]
\label{thm:gzf-ati}
Let $\vdash$ be the set calculus at a tag set that contains \PInf,
\PNind\ and \PFound, at any level (\cref{def:univ-levels}; level~$0$
is the set calculus of \cref{sec:gzf} itself).  At every well-formed
context $\Gamma$ and every expression $u$: if $\vdash$ derives
$\mathbf A \cdot \lambda.\,\dec{(u \cdot v_0)}$ from $\Gamma$, then
$\vdash$ derives $\dec{(\mathbf A \cdot u)}$ from $\Gamma$.  This is
the rule \ati\ at well-formed contexts.  Nothing else is assumed of the
tag set: the statement holds at tag sets without \PSati\ and without
\PRecS, so neither set-level totality nor set-valued recursion is
used.
\thmnames{\isn{rga\_syntax.hat\_gzf\_ati}, \isn{rga\_syntax.hat\_gtg\_ati}}{Session \isn{Hybrids\_ATI}, theory \isn{HAT\_Kit}.}
\end{thm}

\noindent
\emph{Proof idea.}  The calculus has two kinds of value, and no rule
sends a number to a set (\cref{sec:gzf:values}).  A term does.  A
fixed point of \rga's syntax defines, for a number $i$, an expression
$\mathrm{ord}(i)$ (\isn{hat\_on}), and the calculus derives that
$\mathrm{ord}(0)$ is the empty set, that $\mathrm{ord}$ of the
successor of $i$ is the set successor of $\mathrm{ord}(i)$, and that every
$\mathrm{ord}(i)$ is a member of $\NT$ read at sets, the natural
numbers of the type layer (\cref{sec:tsets:sets}); infinity enters
through that set.  The map is injective: from $i\,\jnat$, $j\,\jnat$
and the set equation $\mathrm{ord}(i) = \mathrm{ord}(j)$ the calculus
derives $i = j$, by number induction at a body that mentions sets
(\PNind; \isn{hat\_on\_inj}).  The map is onto the natural-number
set: for every member $y$ of that set the calculus derives that some
number $n$ has $\mathrm{ord}(n) = y$ (\isn{hat\_surj\_N}).  This is
foundation (\PFound): $\in$-induction at the body ``if $y$ is a member
of the natural-number set, then some number has $y$ as its
$\mathrm{ord}$''.  The proof does not first derive that body decided:
the existential over numbers in it is written as a negated universal,
and the rule of $\in$-induction has no decidedness premise.

Now let the premise of the rule be derived from $\Gamma$.  For a member
$y$ of the natural-number set, let $\psi(y)$ be the universal ``every
number $n$ with $\mathrm{ord}(n) = y$ satisfies $u$''.  The calculus
derives $\dec{\psi(y)}$ (\isn{hat\_psi\_B}).  Surjectivity gives a
number $n$ with $\mathrm{ord}(n) = y$.  The premise decides
$u \cdot n$.  If $u \cdot n$ holds, so does $\psi(y)$, by injectivity;
if $u \cdot n$ is refuted, so is $\psi(y)$, at $n$ itself.
The witness $n$ is eliminated toward the conclusion $\dec{\psi(y)}$,
which does not mention $n$.  So the body $\psi$ is decided at every
member of the natural-number set, and the bounded rule
(\cref{sec:base:sets}) decides the universal of $\psi$ bounded by that
set.  If the bounded universal holds, so does $\mathbf A \cdot u$: at
a number $v_0$, instantiate the bounded universal at
$\mathrm{ord}(v_0)$.  If the calculus refutes the bounded universal,
it refutes $\psi$ at some member, hence $u$ at some number, and so
$\mathbf A \cdot u$.  Either way $\mathbf A \cdot u$ is decided.  The
test theory \isn{HAT\_Check} checks at build time that the rules of
set-level totality and of set-valued recursion, and every fact about a
model of the set calculus, are absent from the facts under the
theorem.

With the rule derived, every derivation of \oga\ can be carried out in
the set calculus at these tag sets.

\begin{thm}[The set calculus with infinity, number induction and foundation contains \oga's derivations; classical]
\label{thm:one-oga}
Let $\vdash$ be as in \cref{thm:gzf-ati}: the set calculus at a tag
set that contains \PInf, \PNind\ and \PFound, at any level; in
particular $\vdash$ may be the relation $\vdash^{1}$ of \hga
(\cref{thm:one}).  For every context $\Gamma$, well formed or not, and
every expression $c$: if \oga\ derives $c$ from $\Gamma$, then $\vdash$
derives $c$ from $\Gamma$.  The judgment is the same on both sides;
no translation is applied, since \oga's formulas are expressions of
\rga's language and so of the set calculus.  In particular, every
theorem of \oga\ is a theorem of $\vdash$.
\thmnames{\isn{rga\_syntax.hat\_gzf\_oga} (the set calculus), \isn{rga\_syntax.hat\_gtg\_oga} (every such tag set and level), \isn{rga\_syntax.hat\_gtgA\_oga} (at $\vdash^{1}$)}{Session \isn{Hybrids\_ATI}, theory \isn{HAT\_OGA}.}
\end{thm}

\noindent
\emph{Proof idea.}  The proof is an induction over \oga's proofs in
which each judgment is read at the well-formed part of its context,
the hypotheses that are well-formed formulas of \rga's language
(\isn{oga.hat\_oga\_valid\_into}).  \oga's contexts need not be well
formed, but every hypothesis that a step uses is: the hypothesis rule
concludes only well-formed formulas, and the formulas that a rule
adds to a context are well formed because \oga\ derives only
well-formed formulas.  A weakening by a formula that is not well
formed becomes no step.  Each of \rga's rules is a
rule of $\vdash$ (\cref{sec:base:gcalc}), and \oga's rule \ati\ is the
derived rule of \cref{thm:gzf-ati}, which the reading applies at
well-formed contexts only, where that theorem holds.  Weakening then
returns the hypotheses that the reading dropped
(\isn{oga.hat\_oga\_into}).  The proof uses no soundness fact about
\oga\ or \rga\ for the omega model and no fact about a model of the set
calculus, and the test theory \isn{HAT\_OGA\_Check} checks this at
build time.

The theorem is a containment only.  It does not say whether $\vdash$
derives a sentence of \rga's language that \oga\ does not, and it
transfers nothing of \oga's soundness for the omega
model~\cite{oga-paper} to $\vdash$, whose consistency rests on the
hypotheses of \cref{sec:price,sec:univ:sem}.

\begin{thm}[No certificate evaluation makes every theorem true; classical]
\label{thm:one-not-pg}
Let $\vdash$ be as in \cref{thm:gzf-ati}: the set calculus at a tag
set that contains \PInf, \PNind\ and \PFound, at any level; in
particular $\vdash$ may be the relation $\vdash^{1}$ of \hga
(\cref{thm:one}).  Let $\mathit{Tr}$ and $\mathit{Fa}$ be any two
predicates on expressions such that
\begin{enumerate}
\item if a universal $\mathbf A \cdot w$ is $\mathit{Tr}$, then
  $\vdash$ derives $w \cdot v_0$ from $v_0\,\jnat$ (the certificate
  is the system's own);
\item if a universal $\mathbf A \cdot w$ is $\mathit{Fa}$, then some
  numeral instance $w \cdot \tofn n$ is $\mathit{Fa}$;
\item if a disjunction is $\mathit{Tr}$, then one of its disjuncts is
  $\mathit{Tr}$;
\item if a negation $\neg a$ is $\mathit{Tr}$, then $a$ is
  $\mathit{Fa}$;
\item no expression is both $\mathit{Tr}$ and $\mathit{Fa}$.
\end{enumerate}
Then $\vdash$ derives, from no hypotheses, some expression that is not
$\mathit{Tr}$.  If moreover every expression that \rga\ derives from
no hypotheses is $\mathit{Tr}$, then $\vdash$ derives, from no
hypotheses, a closed sentence of \rga's language that is not
$\mathit{Tr}$.  The theorem has no model hypothesis and no consistency
hypothesis.
\thmnames{\isn{rga\_syntax.hat\_gtgA\_not\_cert\_sound}, \isn{rga\_syntax.hat\_gtgA\_cert\_unsound} (at $\vdash^{1}$); \isn{rga\_syntax.hat\_gtg\_not\_cert\_sound}, \isn{rga\_syntax.hat\_gtg\_cert\_unsound} (every such tag set and level); \isn{rga\_syntax.hat\_gzf\_not\_cert\_sound}, \isn{rga\_syntax.hat\_gzf\_cert\_unsound} (the set calculus)}{Session \isn{Hybrids\_ATI}, theory \isn{HAT\_Cert}.}
\end{thm}

\noindent
The five clauses are halves of the clauses that the definition of
\cref{sec:base:cat} gives the certificate evaluation at the universal,
at disjunction and at negation, with the condition that nothing is
both true and false.  They say nothing about the set formers.  So no
evaluation with the definition's clauses at these three formers makes
every theorem of $\vdash$ true, whatever clauses the evaluation is
given at the set formers, and $\vdash$ is not proof-grounded in the
sense of \cref{sec:base:cat}.  In particular \hga\ is not.  Having no model hypothesis and no consistency
hypothesis, the theorem holds whether or not
the hypotheses of \cref{sec:price} have instances.  At an inconsistent
$\vdash$ the statement is trivial: such a system derives an expression
and its negation, and by clauses~4 and~5 the two are not both
$\mathit{Tr}$.

\emph{Proof idea.}  The test case is the halting family of
\cref{thm:sri-halt}, with its never-halts universal $\mathbf A \cdot
o_x$ at each index $x$, where $o_x$ is \isn{ofam}~$x$.  The premise of \ati\ at $o_x$ is a theorem of
\rga\ (\isn{ofam\_ati\_premise}), and $\vdash$ contains \rga's
derivations, so by \cref{thm:gzf-ati} $\vdash$ derives
$\dec{(\mathbf A \cdot o_x)}$ from no hypotheses at every index.
Suppose that every theorem of \rga\ is $\mathit{Tr}$, as is the case
when every theorem of $\vdash$ is.  The proof splits, by excluded
middle and without saying which case holds, on whether
$\vdash$ derives a never-halts universal at some halting index.

\emph{Case 1: $\vdash$ derives a never-halts universal at some halting
index.}  \rga\ refutes that universal, since \rga\ refutes the
instance at a step by which the computation has halted.  The negation
of the universal is then a theorem of \rga\ and $\mathit{Tr}$, so the
universal is $\mathit{Fa}$ by clause~4 and not $\mathit{Tr}$ by
clause~5; and the universal is a theorem of $\vdash$.

\emph{Case 2: $\vdash$ derives no such universal.}  Every derived
never-halts universal is at a non-halting index, and the indices of
the derived ones form a recursively enumerable set, since derivability
in $\vdash$ is recursively enumerable (\cref{thm:gzf-re}, and
\isn{hat\_gtg\_re} at the levels).  The abstract lemma
\isn{cert\_sem\_gap}, described in \cref{sec:rimp:comp}, then gives a
non-halting index $x$ at which $\mathbf A \cdot o_x$ is neither
$\mathit{Tr}$ nor $\mathit{Fa}$: otherwise the set of non-halting
indices would be recursively enumerable.  The lemma uses clause~1
with the universal introduction of $\vdash$, so that a true universal
of the family is derived, and clause~2 with the truth of \rga's
theorems and clause~5, so that a false universal of the family lies
at a halting index.  By clauses~3 and~4 the
disjunction $\dec{(\mathbf A \cdot o_x)}$ is not $\mathit{Tr}$, and
that disjunction is a theorem of $\vdash$.

In both cases a theorem of $\vdash$ is not $\mathit{Tr}$, and that
theorem is a closed sentence of \rga's language.  The proof
uses no soundness fact about $\vdash$ and no fact about a model of the
set calculus, and \isn{HAT\_Check} checks this at build time.

The proof uses four facts about $\vdash$: its derivable judgments are
recursively enumerable, it contains \rga's derivations, it has \rga's
universal introduction, and it derives the decidedness of every
never-halts universal.  \oga\ has all four, the last by its rule \ati, so the same
theorem holds at \oga.

\begin{thm}[No certificate evaluation makes every theorem of \oga\ true; classical]
\label{thm:oga-not-pg}
Let $\mathit{Tr}$ and $\mathit{Fa}$ be any two predicates on
expressions that satisfy the five clauses of \cref{thm:one-not-pg},
with clause~1 read at \oga: if a universal $\mathbf A \cdot w$ is $\mathit{Tr}$, then
\oga\ derives $w \cdot v_0$ from $v_0\,\jnat$.  Then \oga\ derives,
from no hypotheses, some expression that is not $\mathit{Tr}$.  If
moreover every expression that \rga\ derives from no hypotheses is
$\mathit{Tr}$, then \oga\ derives, from no hypotheses, a closed
sentence of \rga's language that is not $\mathit{Tr}$.  The theorem
has no hypothesis on \oga.
\thmnames{\isn{oga.hat\_oga\_not\_cert\_sound}, \isn{oga.hat\_oga\_cert\_unsound}; \isn{oga.hat\_oga\_cert\_unsound\_witness} names the two cases of the proof}{Session \isn{Hybrids\_ATI}, theory \isn{HAT\_OGA}.}
\end{thm}

\noindent
So no evaluation with the definition's clauses at the universal, at
disjunction and at negation, with \oga's own derivations as the
certificates, makes every theorem of \oga\ true, and \oga\ is not
proof-grounded in the sense of \cref{sec:base:cat}.\footnote{Exclusions
of this kind are stated in the companion
papers~\cite{oga-paper,iga-paper,coind-paper} through the HOL theorem
\isn{gcalc\_ati.ati\_cert\_unsound} (in the IGA paper for \oiga, \iga\
with \ati), which assumes two things of a calculus with \ati: that it is sound at the never-halts universals
(one for each program index; \cref{sec:pgfront:landed}) and that its
theorems are recursively enumerable (\isn{renp}, \cref{thm:gzf-re}).
\Cref{thm:oga-not-pg} has neither hypothesis.}  The theorem and
\cref{thm:one-not-pg} are instances of one generic theorem
(\isn{rga.hat\_not\_cert\_sound\_gen}, \isn{rga.hat\_cert\_gen}), whose
four hypotheses are discharged at \oga\ by HOL theorems
(\isn{oga.oga\_entails\_re}, \isn{oga.entails\_embed}, \oga's universal
introduction, \isn{oga.ofam\_decided}).  The proof does not use \oga's
soundness for the omega
model: \isn{HAT\_OGA\_Check} checks at build time that the listed
soundness facts of \oga\ and of \rga\ for the omega model are absent
from the facts under the theorem.  With that soundness, the case in
which \oga\ derives a never-halts universal at a halting index is
empty: a never-halts universal that \oga\ derives is true in the omega
model (\isn{oga.omega\_sound}) and so lies at a non-halting index
(\isn{rga.omv\_ouniv\_iff})~\cite{oga-paper}.\footnote{The theorem
does not give \cref{thm:one-not-pg} through the containment of
\cref{thm:one-oga}, nor that theorem this one.  A system with more
theorems has more certificates, so clause~1 at $\vdash$ is a weaker
condition than clause~1 at \oga, and \cref{thm:one-not-pg} concludes
about the theorems of $\vdash$, not of \oga.}

\begin{rem}[The rule is not admissible inside $\{\PNind, \PFound\}$; classical]
\label{rem:gzf-ati-sep}
Let the tag set be a subset of $\{\PNind, \PFound\}$, so that the set
calculus has no infinity, no set-level totality and no set-valued
recursion.  Then the rule of \cref{thm:gzf-ati} is not admissible.  Its premise at the halting
family is derivable, and at some non-halting index the set calculus
does not derive, from no hypotheses, that the never-halts universal is
decided (\isn{hat\_nf\_not\_dec}, \isn{hat\_nf\_ati\_not\_admissible}).
So the decidedness of the never-halts universals separates the tag
sets of \cref{thm:gzf-ati} from the tag sets inside
$\{\PNind, \PFound\}$ (\isn{hat\_ati\_inf\_sep}).  Two guards apply.
First, this non-derivability has a warrant that the two theorems above
do not use: the proof interprets these calculi in \rga\ at the
hereditarily finite sets (\cref{thm:price-rga}), where an expression
of \rga's language translates to itself (\isn{hat\_hft\_id}), and then
rests on \rga's soundness for the omega model and on \rga's
disjunction property (\isn{rga\_ouniv\_not\_decided}).  Second, the
tag sets with \PSati\ and without \PInf\ are not covered, and neither
are those with \PRecS; and nothing here says whether
\cref{thm:gzf-ati} holds with fewer packages, so other tag sets,
among them the tag set with infinity alone and the baseline
$\{\PSati, \PInf\}$, fall under neither statement.
\end{rem}

\subsection{Argued and predicted}
\label{sec:pgfront:argued}

The following three exclusions are arguments or predictions, not theorems.  Each is
labeled with the part that is mechanized.  No certificate semantics
for the set sort is formulated in HOL, so the two arguments about set
calculi run through the disjunction property.  At the tag sets that
contain \PInf, \PNind\ and \PFound\ the exclusion is a theorem by
another route (\cref{thm:one-not-pg}), which quantifies over every
evaluation with its five clauses and uses neither the disjunction property nor set-level
totality.  The first two arguments keep their work at the tag sets
that the theorem does not reach.

\paragraph{Set-level totality.}  The argument that set-level totality
is excluded from every proof-grounded set calculus runs as follows.
At set-level totality every pure set formula with set-typed parameters
is derivably decided (\isn{gzf\_pure\_fm\_decided}; classical).  With
the disjunction property each closed pure set sentence is then derived
or refuted.  Derivability is recursively enumerable at every tag set, in the
mechanized sense (\cref{thm:gzf-re}; classical).  Without infinity the derived pure
sentences are true in the hereditarily finite model (\cref{sec:price}).
So the true pure sentences about hereditarily finite sets would be
recursively enumerable and co-enumerable, against the undecidability
of that theory.
With infinity the same steps apply to a consistent calculus (argued):
the essential undecidability of a theory in which arithmetic is
interpretable takes the place of truth in the hereditarily finite
model, and the consistency rests on the model hypotheses of
\cref{sec:price}.
Three steps are not mechanized: the coding of
sentences as a primitive recursive map, the passage from the
disjunction property to decidability, and the undecidability of the
hereditarily finite theory.  So the exclusion of set-level totality
stays an argument.  It reaches tag sets that \cref{thm:one-not-pg}
does not: those with \PSati\ and without infinity, and those with
\PSati\ and \PInf\ that lack \PNind\ or \PFound, among them the
baseline $\{\PSati, \PInf\}$.

At the hereditarily finite sets in an arithmetic
host, set-level totality is arithmetic totality by definition, since
the set quantifier is the universal over the numbers; and no calculus
with \ati that is recursively enumerable and true at the halting
family has a sound certificate semantics over its own derivations
(\isn{gcalc\_ati.ati\_cert\_unsound}; classical~\cite{iga-paper}).
That theorem rests on an abstract lemma (\isn{cert\_sem\_gap}), which
also gives the host $\rgaRI$ of \cref{sec:rimp} its halting
gap: there is one non-halting index at which, for every table $T$
without self-mention (\cref{thm:sri-tab-lv}),
$\rgaRI$ derives neither the never-halts universal nor
its negation from no hypotheses
(\isn{sri\_halting\_undecided\_uniform}; classical).

\paragraph{Infinity with a decided equality.}  The set interface with
infinity decides set equality and membership, and with the natural
numbers of the type layer this is predicted to be incompatible with
the disjunction property.  The first step is mechanized.

\begin{thm}[A separated subset of $\NT$ with a decided equation; classical]
\label{thm:pf-inf}
In every calculus meeting the interface without the natural numbers,
at a well-formed context and a well-formed body $f$: if $f$ is
derivably decided at every member of a set $a$, over every
well-formed extension of the context, then the separated set
$\{x \in a \mid f\,x\}$ is a set and its equality with $a$ is
derivably decided.  At the natural numbers of the type layer (the
interface with infinity): the equality of $\{x \in \NT \mid x \neq
\emptyset\}$ with $\NT$ is decided and refuted, and the equality of
$\{x \in \NT \mid x = x\}$ with $\NT$ is decided and derived.
\thmnames{\isn{gpg\_sep\_eq\_dec}, \isn{gpg\_inf\_ne0\_neq}, \isn{gpg\_inf\_refl\_eq}}{}
\end{thm}

\noindent
The same holds in the set calculus at every tag set containing \PInf,
in particular at $\{\PInf\}$, which has no set-level totality
(\isn{gpg\_inf\_ne0\_neq\_gzf\_inf}, \isn{gpg\_inf\_refl\_eq\_gzf\_inf}).
The bounded rule is not used for the decided equation; it enters only
through the sethood of $\NT$ itself, a separation by a bounded universal
over the power set of the infinity set.  The predicted continuation
takes a recursively inseparable pair of decided bodies: in a
consistent, recursively enumerable calculus with the disjunction
property that meets the interface, each equation of this kind would be
derived or refuted, and the derived ones would separate the pair.  The
inseparable pair and its two families of derivations are not
mechanized, and the conclusion uses the consistency of the calculus,
since an inconsistent calculus has the disjunction property trivially.
If the continuation goes through, \gminus, if consistent, lacks the
disjunction property, and so has no certificate semantics over its own
derivations, even without set-level
totality.  That is a prediction, and it is the only warrant here for
the tag set with infinity alone.

\paragraph{Products over $\NT \to \NT$ by implication.}  The reading by
implication of \cref{sec:tcodes} is predicted to fail at products
over $\NT \to \NT$ in every proof-grounded host with a halting gap.  The
instance at $\lambda g.\, g : (\NT \to \NT) \to (\NT \to \NT)$ at a code
that is total exactly when a computation never halts is a disjunction
(the hypothesis fails, or the codomain's relation holds) of which,
at a point of the gap, neither disjunct is derivable; by the
disjunction property the host would not derive the instance.  Such a code
need not diverge once the computation halts: it suffices that it then
returns a machine value that is not a numeral.

What is missing is a law of the machine:
a code computing the halting test, with its value law at an open
input, which is universality of the machine for one primitive
recursive function.  Until that law is mechanized, the claim that the
positivity guard is necessary for this reading is a prediction, and
\cref{sec:tcodes} does not make it.  The
prediction concerns \rga's implication, which is a disjunction.  The reading of
\cref{sec:rimp} covers products over $\NT \to \NT$ with no guard in a
proof-grounded host (\cref{thm:sri-pgh}), but through a former that is
not a disjunction: rule-implications there are true only through a
certificate and are never refuted (\isn{sri\_ri\_not\_refuted}).  So
that reading neither confirms nor refutes the prediction.

\subsection{Open}
\label{sec:pgfront:open}

Curry excludes the unrestricted rule-implication, but not one
whose antecedents are stratified.  Such a rule-implication is
mechanized: the strict rule-implication of \cref{sec:rimp}, whose
table condition and introduction rule are recalled after
\cref{thm:pf-curry}.  At the
type-layer table $\Tm$ the rank of a product's constant is the size of
the product's domain, no antecedent mentions its own constant, and
the host reads the full universe-free calculus with no guard
(\cref{thm:grk-read}).  The construction is not literally a truth
definition by recursion on rank in Tait's
style~\cite{tait67intensional}: each level of its evaluation is a
least inductive evaluation with certificates, as \rga's is
(\cref{sec:rimp:eval}).  The host is
sound and complete for that extended certificate evaluation, and at
every table computable on codes it is proof-grounded
(\cref{thm:sri-sound,thm:sri-true,thm:sri-pgh}).

Whether $\rgaRI$ is proof-grounded is thereby answered, positively,
for the tables computable on codes.  Two
directions are open.
\begin{itemize}
\item \emph{Reflection for a lower system's checker at an open
  parameter.}  Adoption is keyed to closed formulas.  A reflection rule
  for a lower system's checker at an open code parameter would read
  products over domains of certified codes.  No argument against it
  is known; in particular no obstruction from
  L\"ob's theorem is known for reflecting a strictly lower system.
  The monotonicity of the certificate semantics in the step
  relation and the checker's faithfulness are mechanized; the rule and its
  soundness are not.
\item \emph{A universe.}  No universe has been read in a
  proof-grounded host.  At codes the natural constructions fail at a
  named obligation (\cref{sec:tcodes:limits}); in the hosts
  $\rgaRI$, which are such hosts, no construction is proposed and no
  failing obligation is identified.
  No impossibility is claimed.
\end{itemize}
The full universe-free calculus $\Mc$ is read in a proof-grounded
host: with products over every domain, in the host $\rgaRIM$, which
has no totality rule (\cref{thm:grk-read,thm:sri-pgh}).  Three other
routes do not get there: the implication reading is predicted to fail
at one product; the reading through the set interface with infinity
is predicted to fail, its first step mechanized; and the unrestricted
rule-implication fails, by \cref{thm:pf-curry}.  And the value
statements for the compiled codes of the closed elements of $\NT$ of
$\Mc$ are already derivations in \rga (\cref{thm:tk-codeval-rga}), by two
warrants: one passes through a host with arithmetic totality and its
omega-soundness, the other through the host $\rgaRIM$ and its
soundness, with no totality rule and no omega-soundness
(\cref{thm:grk-codeval}).

\section{The Price Table}
\label{sec:table}

\Cref{tab:price,tab:price-univ} collect the packages of this paper with
their prices.  Each row is a system: the set calculus at a tag set, or a type
calculus in a host.  The columns say what the row's system derives, or
what is shown of it, what the consistency or value result rests on (the
\emph{warrant}), and whether the host stays proof-grounded.

\paragraph{Reading guide.}  The limits of the scope paragraph of
\cref{sec:intro} hold for every row.  In the table's terms: an entry
that states a fact and has no status mark is a HOL theorem (classical), with no hypothesis
when its warrant is ``none'' and under the stated hypothesis
otherwise; ``argued'', ``predicted'', ``open'' and ``not examined''
entries are not theorems; a cross-reference (``as rows~(a)'', ``as the row above'') takes the
status of the rows it names; and ``---'' means that nothing is claimed
in that cell.  The value entries
concern the numeral values of compiled codes under a machine, not
reduction of source terms; consistency with infinity is relative to a
stated hypothesis; and no row claims an ordinal analysis or an
equiconsistency.  The only upper bounds are relative-consistency
statements proved in HOL: that of the first row, by the interpretation
in a calculus with \rga's rules, and those of the type calculi whose
warrant is the consistency of a named system.

The warrant column names the HOL hypothesis or the HOL facts
about a base system that a result uses; ``none'' means a HOL theorem
with no hypothesis.  ``Model hypotheses''
means the fixed-point and class-shaped hypotheses of \cref{sec:price}
(and the stronger full model hypothesis that implies them); none of
them with infinity is instantiated in HOL.

For a type calculus, the warrant is that of the row's reading in the
host, not of the calculus's own consistency.  That no closed element of
$\Fin{0}$ is derivable is known outright for type theory without
universes, by Smith's two-valued
interpretation~\cite{smith88independence}, whose instance at $\Mc$ and
$\Mfin$ is a HOL theorem with no hypothesis (\cref{thm:tc-phi}); it
says nothing about $0 = \Sx\,0 : \NT$.  The term model of
\cref{sec:tcalc:tm} gives both, also with no hypothesis and with no
host (\cref{thm:tc-tm-con}); it is a model, not a reading in a host,
so it has no row.  The quantified totality
sentence at $\NT \to \NT$, one sentence of \rga's language per closed
function, is derived by \rga\ for $\Mpos$ and by $\rgaRIM$ for $\Mc$
(\cref{thm:tk-totall,thm:grk-total}); \rga\ does not derive it for
every closed function of $\Mc$ (\cref{thm:gmd-nottot,thm:gmd-any}).

The proof-grounded column is about the host or system of the row,
never about a calculus read in it.  Its entries are these.
\begin{description}
\item[yes:] a HOL theorem (classical) that the row's host is
  proof-grounded in the one sense of \cref{sec:base:cat}: \rga\ and
  \iga\ are (\cref{sec:base:cat}), and so is the host $\rgaRIM$
  (\cref{thm:sri-pgh}).
\item[no:] a HOL theorem with no model or consistency hypothesis
  (classical; \cref{thm:one-not-pg}, and \cref{thm:oga-not-pg} for
  \oga), about every evaluation with the clauses of
  \cref{sec:base:cat} at the universal, at disjunction and at
  negation.
\item[argued no:] an argument of \cref{sec:pgfront:argued}, with its
  mechanized steps.
\item[predicted no:] a prediction with its first step mechanized.
\item[open:] a question with no argument either way.
\item[not examined:] the paper has neither a theorem nor an argument
  about a certificate semantics for the row's system.
\end{description}
Tags are those of
\cref{sec:gzf}: \PSati is set-level totality, \PNind number induction,
\PFound foundation, \PInf infinity.

The status of each fact behind an entry is in the results table of
\cref{sec:app-results}: most of these facts were checked against the
Isabelle sources by an independent reading, some of the readings with
test theories of their own, and the two parts marked~$^\dagger$ were
mechanized after that reading.

\begin{table}[p]
\centering\footnotesize
\renewcommand{\arraystretch}{1.0}
\begin{tabular}{@{}>{\RaggedRight\arraybackslash}p{0.17\textwidth}%
  >{\RaggedRight\arraybackslash}p{0.31\textwidth}%
  >{\RaggedRight\arraybackslash}p{0.29\textwidth}%
  >{\RaggedRight\arraybackslash}p{0.15\textwidth}@{}}
\toprule
System & What is derived there & Warrant & Proof-grounded?\\
\midrule
\multicolumn{4}{@{}l}{\emph{(a) The set calculus, by tag set}}\\
\addlinespace
no \PInf, no \PSati\ (tags within \PNind, \PFound) &
  the hereditarily finite world; nothing beyond it is claimed &
  none (the hereditarily finite model); also relative to the host,
  by the one-directional interpretation in every calculus with \rga's
  rules &
  open: interpreted in proof-grounded hosts, no semantics of its own\\
\addlinespace
no \PInf, with \PSati &
  ZF without infinity translates (well-formed proofs); with \PNind,
  the consistency sentence of the node-guarded checker of ZFC
  without infinity &
  none (the hereditarily finite model) &
  argued no (set-level totality)\\
\addlinespace
$\{\PInf\}$ &
  the type layer at sets (\cref{thm:ts-reduce}); a decided equation
  of a subset of $\NT$ with $\NT$ (\cref{thm:pf-inf}) &
  model hypotheses; the relative form takes the consistency of
  \gminus\ as a premise &
  predicted no (first step mechanized)\\
\addlinespace
$\{\PSati, \PInf\}$ &
  ZFC translates (well-formed proofs) &
  model hypotheses &
  argued no (given its consistency)\\
\addlinespace
$+\,\PNind$ &
  totality of satisfaction; the consistency sentence of the
  node-guarded ZFC checker, true in the omega model exactly when the coded
  natural-deduction calculus for ZFC has no well-formed proof of
  $\neg(v_0 = v_0)$ &
  model hypotheses (for the system's own consistency) &
  argued no (given its consistency)\\
\addlinespace
$+\,\PFound$ &
  the transfers of the satisfaction-class and unary truth theories;
  arithmetic totality as a derived rule (\cref{thm:gzf-ati}); every
  derivation of \oga\ (\cref{thm:one-oga}) &
  model hypotheses &
  no (\cref{thm:one-not-pg})\\
\midrule
\multicolumn{4}{@{}l}{\emph{(b) The type calculi, by host}}\\
\addlinespace
$\Mfin$ in every calculus with \rga's rules over \rga's own syntax &
  each closed judgment, as host derivations at the hereditarily finite
  sets; products over arbitrary finite domains &
  none (readings); \rga's consistency, from \rga's soundness, for the
  discrimination test &
  yes (host \rga or \iga)\\
\addlinespace
$\Mfin$ in \gzf at $p$, $\PInf \notin p$ &
  no closed element of $\Fin{0}$; the discrimination test$^\dagger$ &
  none (the hereditarily finite model) &
  as rows (a)\\
\addlinespace
$\Mpos$ in \rga &
  each judgment over a valid context, as \rga derivations; totality
  at $\NT$ as an existential; a unique numeral value of the compiled
  code &
  readings: none beyond \rga's rules; value: \rga's witness property
  and consistency, from \rga's soundness and completeness at closed
  sentences; consistency: \rga's consistency, from \rga's soundness &
  yes (host \rga)\\
\addlinespace
$\Mc$ in \gminus &
  no closed element of $\Fin{0}$; not $0 = \Sx\,0$ &
  model hypotheses; or the consistency of \gminus$^\dagger$ &
  predicted no (the host)\\
\addlinespace
$\Mc$ in \oga (every omega-sound host with \ati) &
  each judgment over a valid context, as host derivations; a unique
  numeral value of the compiled code, also as an \rga derivation &
  readings: \ati; value: \ati, the host's omega-soundness, \rga's
  omega-soundness, \rga's closed-value theorem; consistency: \ati and
  the host's omega-soundness; the value in \rga and the consistency
  also by the row for \rgaRIM, without \ati or omega-soundness &
  no (\oga; \cref{thm:oga-not-pg})\\
\bottomrule
\end{tabular}
\caption{The price table.  Rows (a) give the set calculus at a tag
set, each row adding to the one above where it starts with $+$.  Rows
(b) give a type calculus read in a host, and continue in
\cref{tab:price-univ}.  The theorems behind each
entry are in \cref{sec:tsets,sec:tcodes,sec:rimp,sec:pgfront} and, for
rows (a), \cref{sec:transl,sec:price,sec:adopt}; their Isabelle names
are in \cref{sec:app-results}.  The entries of the last column are
explained in the reading guide.  $^\dagger$Mechanized after the
independent reading described in the reading guide.}
\label{tab:price}
\end{table}

\begin{table}[p]
\centering\footnotesize
\renewcommand{\arraystretch}{1.0}
\begin{tabular}{@{}>{\RaggedRight\arraybackslash}p{0.17\textwidth}%
  >{\RaggedRight\arraybackslash}p{0.31\textwidth}%
  >{\RaggedRight\arraybackslash}p{0.29\textwidth}%
  >{\RaggedRight\arraybackslash}p{0.15\textwidth}@{}}
\toprule
System & What is derived there & Warrant & Proof-grounded?\\
\midrule
\multicolumn{4}{@{}l}{\emph{(b) The type calculi, by host, continued}}\\
\addlinespace
$\Mc$ in \rgaRIM, at the type-layer table $\Tm$
  (\cref{sec:rimp}) &
  each judgment over a valid context, as host derivations, with
  products over every domain and no guard; totality at $\NT$; a unique
  numeral value of the compiled code, in the host and as an \rga
  derivation; no closed element of $\Fin{0}$, not $0 = \Sx\,0$; the
  quantified totality sentence of every closed function, one of which
  \rga\ does not derive (\cref{thm:gmd-nottot}) &
  readings: none beyond the host's rules, the two rules for
  rule-implications among them (no soundness, no \ati); values and
  consistency: the host's soundness for the extended certificate
  evaluation, which uses the table condition, and for the \rga form
  also \rga's closed-value theorem; no omega-soundness of any system &
  yes (\cref{thm:sri-pgh})\\
\addlinespace
the host \rgaRIM &
  derivability recursively enumerable, in the mechanized sense of
  \cref{thm:gzf-re}, and not recursive; the rule of \ati\ not
  admissible &
  none (\cref{thm:grk-re,thm:sri-undec,thm:grk-noati}); non-recursiveness and the non-admissibility of \ati\ go through
  soundness for the extended certificate evaluation, the latter at the
  universal table (\cref{thm:sri-noati}) &
  yes, as the row above\\
\addlinespace
a calculus with a universe, at codes, in a proof-grounded host &
  --- &
  --- &
  open\\
\addlinespace
$\Mu$ in \gminus &
  no closed element of $\Fin{0}$; not $0 = \Sx\,0$ &
  the fixed-point hypothesis and an element satisfying the universe
  formula &
  predicted no (the host)\\
\midrule
\multicolumn{4}{@{}l}{\emph{(c) The set calculus at a level with universes (\cref{sec:univ})}}\\
\addlinespace
level $n \ge 1$ or $\lvA$, any tag set &
  for each axiom instance of \zfc, its relativization to any universe
  (separation and replacement at every well-formed source formula);
  the translated axiom of infinity (through the inductive member of
  the universe formula); no set-level totality used &
  the level-$n$ model hypothesis (a chain of $n$ universes in a
  fixed-point model), or the universe-axiom hypothesis; no instance
  constructed &
  no at tag sets with \PInf, \PNind, \PFound\
  (\cref{thm:one-not-pg}); otherwise not examined\\
\addlinespace
$+\,\PNind, \PSati$ &
  the consistency sentence of the node-guarded checker for \zfc\ with
  one more axiom row, the level's own axiom; not a consistency
  statement about a level, and no exactness theorem &
  the same hypotheses (for the level's own consistency) &
  as the row above\\
\addlinespace
level $0$, no \PInf &
  no level's axiom (not derivable) &
  none (the hereditarily finite model) &
  as rows (a)\\
\midrule
\multicolumn{4}{@{}l}{\emph{(d) The type calculus with indexed universes (\cref{sec:tsets:tower})}}\\
\addlinespace
$\Mun{n}$ in level $n$ at $\{\PInf\}$ &
  no closed element of $\Fin{0}$; not $0 = \Sx\,0$; in the empty
  context, not $\cUl{l} : \Ul{l}$ &
  the level-$n$ model hypothesis; for $\Mun{\omega}$ an omega-sequence
  of universes or the universe-axiom hypothesis (for self-membership:
  an omega-sequence); no instance constructed &
  not examined\\
\addlinespace
$\Munfin{0}$ in level $0$ at the empty tag set &
  no closed element of $\Fin{0}$ &
  none (the hereditarily finite model) &
  open (as rows (a))\\
\bottomrule
\end{tabular}
\caption{The price table, continued: the rest of part (b), the levels
with universes and the
type calculus with indexed universes.  The columns are those of
\cref{tab:price}.  ``Not examined'' means that the paper has neither a
theorem nor an argument about a certificate semantics for the row's
system.  The theorems behind the entries are in
\cref{sec:rimp,sec:pgfront,sec:univ,sec:tsets,sec:tcodes}.}
\label{tab:price-univ}
\end{table}

\clearpage

\paragraph{What the table says.}  Three lines run through it.  First,
the price of the set packages sits in infinity: every row without
\PInf has a warrant with no hypothesis, and every row with \PInf rests
on a model hypothesis that HOL does not instantiate, or on the
consistency of a named set calculus as a premise.
The rows of parts (c) and (d) repeat this line one step up: a
level with a universe derives more, the relativized axioms of \zfc\
inside a universe without set-level totality and a consistency
sentence with one more axiom row, and every consistency statement
about such a level rests on a hypothesis about a structure with
universes, of which no instance is constructed; the type calculus
with $n$ indexed universes inherits the warrant of level $n$.

Second, the reading at sets and the three instances of the reading at
codes, which the introduction lists, have
four warrants.  The reading at sets inside the set calculus rests on
the model hypotheses, or on the consistency of \gminus\ as a premise;
its finite part, the calculus without the natural numbers read at
the hereditarily finite sets, rests on no hypothesis and stays in
proof-grounded hosts.  The first instance of the reading at codes, in
\rga\ for the positive-domain
sub-calculus, rests on the semantic facts about \rga\ and stays in
\rga.  The second instance, in hosts with arithmetic totality for the
full universe-free calculus, rests on that rule with omega-soundness
and leaves proof-grounded territory.  The third instance, in \rga\
extended by a new package, the strict rule-implication \sri, at the
type-layer table $\Tm$, covers the same full calculus; its host has
no totality rule and its warrant uses no omega-soundness, and it pays
instead with a table of constants under a
table condition and with a soundness theorem for its own extended
evaluation.  These are warrants of the readings, not of the
consistency of the universe-free calculus itself (the reading guide):
what the readings add is that the host
derives each judgment's reading, and with it the value statements
about compiled codes.

Third, the proof-grounded column has three kinds of ``yes'': the
finite world, products over positive domains in \rga, and the full
universe-free calculus in the host $\rgaRIM$, which is proof-grounded
(\cref{thm:sri-pgh}) and derives a sentence of \rga's language that
\rga\ does not derive (\cref{thm:gmd-nottot}).  The plain ``no''
entries are two theorems, one for the set calculus
(\cref{thm:one-not-pg}) and one for \oga\ (\cref{thm:oga-not-pg}).  The ``argued no'' and
``predicted no'' entries are not theorems, and the row for a calculus
with a universe at codes in a proof-grounded host is open.

\paragraph{The largest system, and consistency.}  The rows (a) and (c)
of the tables have a largest system, \hga, the set calculus with all five
packages at the level with the universe axiom; \cref{thm:one} of
\cref{sec:table:one} states what holds of it, as the paper's main
result.  \Cref{sec:table:con} sorts what is known about the
consistency of every row's system into three grades: outright, under a
stated model hypothesis, and bounded from below by a theorem.

\section{Related Work}
\label{sec:related}

The paper sits where several lines of work meet: interpretations of
type theory in type-free theories, operational semantics of types,
explicit mathematics and operational set theory, truth over set
theory, set-theoretic models of type theory, universes in proof
assistants, and illative logic.  This section places it by lineage.
The grounded systems themselves, \rga, \iga, \oga and the set theory
of the sets paper, come from the companion papers, and their relation to the
literature is discussed in those papers~\cite{rga-paper,iga-paper,%
oga-paper,gset-paper,goedel-paper}.

\paragraph{Type theory in type-free and partial theories.}  The reading
at codes follows Smith's interpretation of Martin-L\"of's type theory
in a type-free theory of propositions~\cite{smith84interpretation}: a type is read as a propositional function on type-free objects, and
the reading of the universe uses the truth of propositions.
  Smith's theory of
propositions descends from Aczel's Frege structures~\cite{aczel80frege},
in which a truth predicate on a type-free combinatory algebra carries
the logic, and Kahle's work on truth in applicative theories and on
universes over Frege structures continues that
line~\cite{kahle01truth,kahle03universes}.
Beeson read Martin-L\"of's theory without universes in theories of
partial functions by realizability~\cite{beeson85foundations}, after
Kleene's realizability for arithmetic~\cite{kleene45interpretation}.
The reading at codes belongs to the line of \emph{formalized}
realizability, in which the realizability relation is a formula of a
formal theory and the soundness theorem is a schema whose instances
are derivations of that theory: Troelstra's metamathematical
investigation of intuitionistic arithmetic is the standard account,
with the models of the hereditarily recursive and hereditarily
effective operations~\cite{troelstra73metamathematical}.
Smith describes his own interpretation as one that ``can also be
viewed as a formalized realizability interpretation'', and contrasts
it with Beeson's realizability interpretation of Martin-L\"of's
theory~\cite{beeson82recursive}, which uses numbers as realizers where Smith uses combinator
terms~\cite[pp.~730--731]{smith84interpretation}.
Here the relations are formulas of an arithmetic host and the
soundness theorem is such a schema, each instance a host derivation.
A judgment holds when the host derives its relation instance at every
host context, a uniformity that resembles the worlds of a Kripke-style
logical relation, with host contexts as worlds.

The present reading differs in what plays the role of the type-free
theory.  The host is a grounded arithmetic, whose implication is
introduced only at a decided hypothesis, and the product's clause is
an implication, so the reading meets that restriction directly.  The
paper treats this obstruction in three ways: a guard on product
domains, a totality rule, and a stratified rule-implication.  In \rga
the reading covers products over positive domains, and in a host with
arithmetic totality it covers products over every domain
(\cref{sec:tcodes}).  A third host, $\rgaRIM$, replaces the
implication in the product's clause by the strict rule-implication
(\sri) over constants indexed by the size of the domain, and covers
products over every domain with no totality rule (\cref{sec:rimp}).
The universe is where the reading stops:
no universe has been read at codes (\cref{sec:tcodes:limits}).

\paragraph{Partial equivalence relations and operational semantics.}
Reading types as partial equivalence relations on the terms of an
untyped operational semantics goes back to the hereditarily effective
operations~\cite{troelstra73metamathematical} and is the method of Allen's
non-type-theoretic definition of Martin-L\"of's
types~\cite{allen87nontype} and of Harper's construction of type
systems over an operational semantics~\cite{harper92constructing}, the
semantics behind Nuprl~\cite{constable86implementing}.  There the
relations are defined in a classical metatheory and the computation
system is given.  Here the relations are fixed formulas of the host,
the machine is a closed table of the host, and soundness says that the
host derives each relation instance: a semantics of the calculus in
the host's provability, stated in HOL.  The term model of
\cref{sec:tcalc:tm} is the classical construction itself, on the
calculus's own terms under a weak-head reduction, and serves for
consistency and evaluation; it is not a reading in a host.

Tait's method of defining such readings by recursion on types, with
the intensional functionals of finite type~\cite{tait67intensional},
is the nearest classical precedent for the host $\rgaRIM$ of
\cref{sec:rimp}, whose constants are ranked by the size of a
product's domain.  At that host's table, the type-layer table, no
antecedent mentions a constant of its own rank, and the strata of the
host's evaluation, the levels, reduce to the ranks
(\cref{thm:sri-compat}).  At a general table the evaluation is not
literally a definition by recursion on types: a level is a pair of a
constant's rank and the value of its first slot, ordered with the rank
first, and each level is a least inductive evaluation with
certificates (\cref{sec:rimp:eval}).

A second analogy, not a theorem, indicates why the table condition
matters for consistency.  The value clause of a rule-implication
reads the truth of its antecedent in a negative position, which
cannot sit in one monotone inductive definition; reading it from a
parameter fixed at lower levels is the familiar stratification of the
computability constructions of Tait and
Girard~\cite{tait67intensional,girard72interpretation}, and the data
that meet the other conditions of a table but violate the table
condition (\cref{thm:sri-bad}) collapse as an
unstratified universe does in Girard's
paradox~\cite{hurkens05simplification}.

\paragraph{Explicit mathematics and operational set theory.}
Feferman's explicit mathematics~\cite{feferman75language} adds
classifications, names of classes with a membership relation, to an
applicative theory, and his operational set
theory~\cite{feferman09operational} adds an applicative structure to
set theory; J\"ager studied the strength of operational set theory
and its variants with unbounded existential
quantification~\cite{jaeger07ost,jaeger09full}, and Cantini and
Crosilla built constructive set theory with
operations~\cite{cantini08constructive}.  Universes have been studied
in explicit mathematics as well: J\"ager, Kahle and Studer treat the
limit axiom, ordering principles for universes, least universes and
name induction there~\cite{jaeger01universes}.
These theories combine an
untyped applicative layer with a set or class layer, as the two
readings of this paper do, but as one theory with a fixed logic.  The
packages here are added to a grounded base one at a time, each with
its own warrant, and the logic of the combination is the base's.
Feferman's logic of definedness~\cite{feferman95definedness} is the
nearest classical analog of the existentials that the host derives, such as
the totality statements of \cref{sec:tcodes}.

\paragraph{Truth and satisfaction over set theory.}  What the set
packages buy (\cref{sec:adopt}) is satisfaction for set formulas, the consistency
sentence of a coded checker for ZFC, and truth theories over sets.
Axiomatic truth and satisfaction theories over arithmetic and set
theory are surveyed by Halbach~\cite{halbach11axiomatic} and
Cantini~\cite{cantini96logical}; Fujimoto studies systems of truth
over set theory and correlates them with subsystems of Morse--Kelley
class theory~\cite{fujimoto12classes}.  The satisfaction-class and
unary truth theories of \cref{sec:adopt} are axiomatic theories of
that kind.
Satisfaction classes were introduced by Krajewski~\cite{krajewski76nonstandard}, who showed
among other things that every model of ZF has an elementary extension
carrying a full satisfaction class, as Enayat and Visser
report~\cite{enayat15new}.
A satisfaction class in that literature is a subset of a model, added
from outside, that obeys the compositional clauses.  The satisfaction
term of \cref{sec:adopt:sat} is of a different kind: a defined
fixed-point expression of the calculus.  What it shares with a full
satisfaction class is its totality (\cref{thm:adopt-tot}) and the
compositional clauses, which the set calculus with set-level totality
and number induction derives as closed sentences
(\cref{thm:adopt-clauses}).

The consistency sentence of \cref{sec:adopt} is an instance of a
standard phenomenon: a truth or satisfaction theory whose schemas reach formulas that
mention the truth predicate
proves the consistency of its base theory, as compositional truth with
full induction does over Peano arithmetic~\cite{halbach11axiomatic};
over \zf\ the schemas are separation and
replacement~\cite[Proposition~21]{fujimoto12classes}.
Here number induction at set bodies, with separation and replacement
at bodies that mention the satisfaction term, plays that role (\cref{sec:adopt}).
The open question whether \gbase, which lacks it, derives the sentence
has as its classical comparator the conservativity of compositional
truth without extended induction: that theory is conservative over its
base.  As Leigh reports, the result was first established by Barwise
and Schlipf and later, independently, by Kotlarski, Krajewski and
Lachlan~\cite{kotlarski81construction} for Peano arithmetic, by
model-theoretic arguments; Leigh's cut-elimination argument gives it
for every elementarily axiomatized theory in a finite language that
interprets a weak arithmetic with exponentiation ($\mathrm{I}\Delta_0 +
\mathrm{exp}$)~\cite{leigh15conservativity}.

The comparison with compositional truth is an analogy: in a paracomplete setting the classical
result settles nothing about the open question.  What a consistency sentence
expresses depends on how the axiom set is presented, as Feferman
showed~\cite{feferman60arithmetization}; the checker of
\cref{sec:adopt} presents the axioms row by row, as a primitive
recursive table.
The consistency transfers of \cref{sec:transl,sec:adopt} are
relative-consistency statements proved in HOL, not mechanized as proof
transformations in a weak arithmetic; they give a lower bound on the
consistency of the set calculus at their tag sets and no upper bound.

\paragraph{Set-theoretic models of type theory, and types and sets.}
That extensional type theory without universes has a model in which
types are sets, products are sets of functions and identity types are
subsingletons is folklore (Werner describes the idea as very common and
gives the proof-irrelevance semantics of the calculus of inductive
constructions in this form~\cite[Section~3]{werner97sets}).  The
reading of \cref{sec:tsets} is that
model carried out inside a grounded set calculus, with judgmental
equality read as derivable set equality.  The other direction, sets
in type theory, is Aczel's interpretation of constructive set theory
in Martin-L\"of's type theory~\cite{aczel78type}, with realizability
models of constructive set theory as a related
route~\cite{mccarty84realizability,rathjen06realizability}.  Werner's
``Sets in types, types in sets''~\cite{werner97sets} relates the calculus of
inductive constructions and set theory in both directions, with
inaccessible cardinals for the universes, which is the kind of warrant
that the universe hypotheses of \cref{sec:tsets:univ,sec:univ:sem}
would need if they were related to ZF; no such relation is proved
here.

\paragraph{Universes in proof assistants.}  Tarski--Grothendieck set
theory is the foundation of Mizar~\cite{trybulec90tarski,pak20grothendieck}; Isabelle/ZF
builds set theory in a generic logical framework~\cite{paulson93set};
and Lean4Lean verifies a typechecker for Lean, in
Lean~\cite{carneiro26lean4lean}.
The levels of \cref{sec:univ} put universes of that style in front of
the grounded set calculus, as closed axioms: the chain sentences, and
the universe axiom in the Grothendieck form of Tarski's Axiom~A.  They
differ from a foundation such as Mizar's in what the base supplies.
The base here is a paracomplete calculus, in which an unrelativized
schema needs a decidedness certificate, and the relativization of each
axiom of \zfc\ to a universe is derivable without set-level totality
(\cref{thm:univ-zfc}).  On the type side, Martin-L\"of's universe in
Tarski's style is, in Dybjer's analysis, the first example of a
simultaneous inductive-recursive definition, and Dybjer compares
universes in type theory with Grothendieck universes in set
theory~\cite{dybjer00general}; the calculus of
\cref{sec:tsets:tower} has a tower of such universes, read at sets as
a membership chain of set-theoretic universes, the types-in-sets
direction of Werner's two encodings~\cite{werner97sets}.  The universe of $\Mu$, and
each universe of the tower, is read under a hypothesis on elements of
a model.

\paragraph{Conditionals over paracomplete bases.}
Restricted or stratified conditionals over paracomplete bases have
precedents.  Kripke's theory of truth gives a paracomplete
truth predicate as a least fixed point~\cite{kripke75outline}, and
Halbach and Horsten axiomatize it~\cite{halbach06axiomatizing}.
Feferman's survey of type-free theories weighs the conditionals of
partial logics, notes that Kleene's strong three-valued logic has no
deduction theorem for its conditional, and promotes the intensional
biconditional of Aczel and Feferman~\cite{aczel80curry}, which keeps the truth and
comprehension schemes consistent~\cite{feferman84toward}.  Field adds
to Kripke's paracomplete base a conditional that escapes Curry's
paradox~\cite{field08saving}.  Fitch's basic logic avoids the
paradoxes by omitting negation, and has no
conditional~\cite[p.~114]{fitch42basic}.
The strict rule-implication of \cref{sec:rimp} differs from each of
the conditionals above in its side
condition: numbers in the slots and a syntactic condition on a table
of constants (the table condition of \cref{def:sri-tab}), in place of a semantic
restriction on the antecedent.

\paragraph{Illative logic and Curry's paradox.}  Curry's paradox shows
that a type-free calculus with an unrestricted implication and fixed
points is trivial~\cite{curry42inconsistency}.  Illative combinatory
logic restricts the introduction of implication and of the restricted
quantifier to hypotheses that are propositions.  Barendregt, Bunder
and Dekkers give systems of illative combinatory logic complete for
first-order propositional and predicate calculus~\cite{barendregt93systems},
and Czajka gives semantic consistency proofs for systems of illative
combinatory logic~\cite{czajka13higher,czajka15semantic}.  The
grounded calculi make the same restriction in their own terms, a
decided hypothesis, and \cref{thm:pf-curry} is Curry's argument for
the unrestricted rule-implication, which drops that side condition, mechanized over every calculus with
\rga's rules.  The strict rule-implication of \cref{sec:rimp} makes a
different restriction: its introduction rule asks no decidedness of
the antecedent, only that the former's slots be numbers, and its
table condition (\cref{def:sri-tab}) limits the
constants that an antecedent mentions.  The
Curry fixed point of that former has no value, so the introduction
rule cannot fire at it (\cref{thm:sri-curry}); and the soundness theorem cannot drop its condition on
the table, since one-constant data that meet the other conditions
derive $0 = 1$ (\cref{thm:sri-bad}).

\paragraph{The companion paper on the strict rule-implication.}  The
package of \cref{sec:rimp} is the subject of a paper of its
own~\cite{siga-paper}, which develops its general theory.  The two
papers rest on one mechanization of the host; the opening of
\cref{sec:rimp} says which part is whose, and the names line of each
theorem of that section that both papers have names its counterpart.  The predicate of a proof-grounded host is that
paper's (its definition ``Proof-grounded host''), and
\cref{thm:sri-pgh} is the analog, for the host with no extra step, of
its theorem ``Hosts are proof-grounded''.  Of the two papers, only that one constructs tables with a level
slot and guarded self-mention (its theorem ``The consolidated table''
and its subsection ``One table with a level slot and a bound''), has
the unconditional control for the slot premises (its proposition ``A
control for the slot premises''), and mechanizes G\"odel's second
incompleteness theorem for the hosts with the fixed-point rule (its
theorem ``Second incompleteness at finite tables'').  This paper uses
the package for one purpose, the reading of a type calculus at the
type-layer table.  Its own part is that table, the reading there,
what the table costs (the host there is proof-grounded and not
conservative over \rga, \cref{thm:sri-pgh,thm:gmd-nottot}), and the
further results that the opening of \cref{sec:rimp} lists.

\paragraph{HOL and ZF.}  The metatheory of this paper is Isabelle/HOL.
Kun\v{c}ar and Popescu show that its definitional mechanisms preserve
consistency with respect to HOL's standard set-theoretic
semantics~\cite{kuncar18consistent}.  Every classical result of the
paper is a theorem of that metatheory.  That each one transfers to a
theorem of ZF with the usual reading is a prediction; it is not
mechanized.

\section{Conclusion and Open Problems}
\label{sec:concl}

One grounded base is extended in three ways.  Two are packages of
rules: the set packages and the strict rule-implication.  The third is
the type layer, which is not added as rules but read in the systems.
The set packages come with the set sort.  The set calculus translates ZFC
over well-formed proofs and, with number induction, derives the
consistency sentence of a checker for ZFC that is exact for the coded
calculus, and the compositional clauses of its satisfaction term as
closed sentences.  Universes are added to the set calculus as levels,
closed axioms in front of it; inside any universe the calculus derives
the relativization of each axiom of ZFC, one derivation per axiom
instance, without set-level totality.  The type layer is a
Martin-L\"of-style type calculus, read at sets inside the
set calculus and at codes in three arithmetic hosts, the third of them
\rga\ with the strict rule-implication (\sri)
over a table $T$ of ranked constants, which gives the host $\rgaRI$.

The results on the side of sets hold together in one system, \hga, the set
calculus with all five packages at the level with the universe axiom
(\cref{thm:one}, the paper's main result).  It contains \rga's derivations and the translated
theorems of \zfc.  So
grounded reasoning coexists with classical set-theoretic reasoning in
a single system, which is consistent under a model hypothesis.  Under the
hypotheses of \cref{thm:one} the closed theorems of that system in
\rga's language are true in the omega model, so that it is
omega-grounded for them.  The system is not proof-grounded in the
sense of \cref{sec:base:cat}: arithmetic totality is a derived rule of
the system, and no certificate evaluation makes every theorem of the
system true (\cref{thm:gzf-ati,thm:one-not-pg}; classical, with no
model or consistency hypothesis).  With that rule the system derives
whatever \oga\ derives (\cref{thm:one-oga}), and \oga\
itself is not proof-grounded (\cref{thm:oga-not-pg}).

Each package carries its price, and \cref{tab:price,tab:price-univ} record it.
Without the infinity package the set calculus is consistent by a
theorem with no hypothesis (\cref{thm:price-fin}).  With infinity every
consistency statement rests on a model hypothesis that HOL does not
instantiate, or on the consistency of a named set calculus as a
premise; every consistency statement about a level with a universe
rests on a hypothesis about a structure with universes, of which no
instance is constructed.

The type layer is read in proof-grounded hosts in three cases: its
finite part, at the hereditarily finite sets; the products over
positive domains, at codes in \rga; and the full universe-free
calculus, at codes in $\rgaRIM$, \rga\ extended by the strict
rule-implication at the type-layer table $\Tm$ (\cref{thm:sri-pgh}).
The full calculus is also read at codes in every host with arithmetic
totality, outside proof-grounded territory (for \oga\ a theorem,
\cref{thm:oga-not-pg}; the value theorems there also use
omega-soundness).  The host $\rgaRIM$ has no totality rule and is
proof-grounded in the sense of \cref{sec:base:cat}
(\cref{thm:sri-pgh}); its derivability is recursively enumerable, in
the mechanized sense of \cref{thm:gzf-re}, and not recursive, and the
rule of arithmetic totality is not admissible in it.  The type package is not free: the host derives a sentence of \rga's
language, the totality sentence of the compiled code of a term for a
diagonal function, that \rga\ does not derive (\cref{thm:gmd-nottot}).

The two kinds of package thus have different prices
(\cref{sec:rimp:price,sec:table:con}).  The strict rule-implication
keeps the host proof-grounded, the host's consistency is a HOL theorem
with no hypothesis, and at the type-layer table the host is not
conservative over \rga.  With the set
packages, set-level totality and infinity among them, the calculus
derives the translated theorems of \zfc, and its consistency then
rests on a model hypothesis.

Throughout, the type layer is a provability account: its value results
at codes are about the numeral values of compiled codes under a
machine.  Only the term model evaluates source terms, closed elements
of the natural numbers under a weak-head reduction; nothing is claimed
about normalization or about open source terms.

\paragraph{Limits.}  The limits of what the paper shows are these.
\begin{itemize}
\item \emph{Joining the Hilbert link.}  The exactness of the
  consistency sentence is about a coded natural-deduction calculus
  for ZFC over well-formed proofs, and the link to a textbook Hilbert
  system is one-directional and is proved separately
  (\cref{sec:transl,sec:adopt}).  A theorem joining the two is not
  mechanized.
\item \emph{Well-formed proofs.}  The translation of ZFC is stated for
  proofs that stay within well-formed formulas.  That this calculus is
  conservative over the unrestricted one is predicted, not proved.
\item \emph{A universe at codes.}  No instance of the reading at codes
  covers $\Mu$ or the calculus with indexed universes of
  \cref{sec:tsets:tower}.  In the first two hosts the failing obligation is
  implication introduction at the truth atom of an open code
  (\cref{sec:tcodes:limits}); for the hosts $\rgaRI$ no failing
  obligation is identified, and nothing is claimed.
\item \emph{Elaboration from Smith's terms.}  The comparison with
  Smith's theory goes one way, through a transcription
  (\cref{thm:tc-smith}).  An elaboration of Smith's type-free objects
  into the annotated syntax of $\Mc$ is a prerequisite for any converse
  direction; it is not mechanized.
\item \emph{The three instances at codes.}  The three instances of the
  reading at codes share their relation formulas, and the value
  statement in \rga\ and the consistency of $\Mc$ obtained through the
  second instance and through the third are the same propositions, but
  no theorem derives one instance from another
  (\cref{sec:tcodes:limits,sec:rimp:limits}).
\item \emph{The host $\rgaRI$.}  The host of
  \cref{sec:rimp} is proof-grounded in the sense of \cref{sec:base:cat}
  at every table computable on codes
  (\cref{thm:sri-pgh}).  No table with self-mention
  (\cref{sec:rimp:pkg}) is constructed here; the companion paper
  constructs such tables~\cite{siga-paper}.  The extension of the
  uniformity theorem to such tables is the open question stated after
  \cref{thm:sri-noati}.  \Cref{sec:rimp:limits} lists the host's
  further limits.
\end{itemize}

\paragraph{Open problems.}  The open problems are these.
\begin{itemize}
\item \emph{Values and judgmental equality.}  The value theorems at
  codes concern the compiled code of a closed element of $\NT$ under
  the machine (\cref{sec:intro}, scope).  The term model evaluates the
  element itself and gives judgmentally equal closed elements one
  numeral (\cref{thm:tc-tm-eval}).  One direction between the
  calculus's equations and the code values is mechanized: when $\Mc$
  derives $\Jeleq{}{c}{\Sx^n\,0}{\NT}$ for a closed $c$, \rga\ derives
  that the code of $c$ has the value $n$ (\cref{thm:gmd-codeval}).  The
  converse is open: that $\Mc$ derives $\Jeleq{}{c}{\Sx^n\,0}{\NT}$
  when $n$ is the value of the code of $c$, or the value of $c$ in the
  term model (judgmental canonicity), is neither proved nor refuted.
  Nor does a general theorem relate the term model's evaluation of a
  closed element to the value of its compiled code.  The term model
  covers neither the universe nor the literal transcription of Smith's
  rules.
\item \emph{Totality sentences in \rga.}  For every closed $f : \NT \to
  \NT$ of $\Mc$, $\rgaRIM$ derives one quantified sentence of \rga's
  language saying that the compiled code of $f$ has a value at every
  number (\cref{thm:grk-total}); \rga\ itself derives the same sentence
  for every such $f$ of the positive-domain sub-calculus $\Mpos$
  (\cref{thm:tk-totall}).  \rga\ does not derive it for every closed
  $f$ of $\Mc$, and so $\rgaRIM$ is not conservative
  over \rga\ for \rga's language (\cref{thm:gmd-nottot,thm:gmd-any}).
  Open: which sentences of \rga's language the host adds beyond these
  totality sentences; a bound from above on the functions whose
  totality sentences the host derives; and a faithfulness theorem for
  the compiler beyond the machine values at numerals
  (\cref{thm:gmd-codeval}).
\item \emph{The frontier.}  A reflection rule for a lower system's
  checker at an open parameter, and a universe in a proof-grounded
  host, are open (\cref{sec:pgfront:open}); the exclusions of set-level totality, of
  infinity with a decided equality and of the implication reading over
  $\NT \to \NT$ are argued, the first two with their first steps
  mechanized, and their completion is predicted (\cref{sec:pgfront:argued}).
  At the tag sets with infinity, number induction and foundation the
  exclusion of the set calculus is a theorem (\cref{thm:one-not-pg});
  other tag sets, among them the tag set with infinity alone and the
  baseline with set-level totality and infinity, are not reached by
  that theorem.
\item \emph{Consistency.}  \Cref{sec:table:con} maps what is known:
  outright for \rga, for the rule-implication hosts and for the set
  calculus without infinity, and under a model hypothesis for
  everything with infinity or a universe.  A broader treatment is
  future work: G\"odel's second theorem for the set calculus and its
  levels, a checker for the set calculus and its levels, and with it
  the question whether a level derives a consistency sentence of the
  level below (\cref{sec:univ:not}).
\item \emph{Strength.}  The proof-theoretic strength of the set
  calculus with infinity or with set-level totality, and of the hosts
  of the type calculi, is open.  For the host $\rgaRIM$ one separation
  from \rga\ is a theorem (\cref{thm:gmd-nottot}), and no comparison of
  that host with the set calculus is proved.  The translation gives a lower bound
  (\cref{cor:transl-con}), and the tag sets without set-level
  totality, infinity and set-valued recursion have their consistency
  bounded by that of a host with \rga's rules (\cref{thm:price-rga});
  apart from these relative-consistency bounds and those of the
  readings of the type calculi (\cref{sec:table:con}), no upper
  bound, no ordinal analysis and no equiconsistency is claimed.
  For the base system \rga, what is known is recalled after this
  list.
\item \emph{Universes.}  The levels of \cref{sec:univ} make a
  universe an axiom in front of the set calculus, and the price of a
  level is a hypothesis about a structure with universes.  No instance
  of such a hypothesis is constructed.  That every instance of the full model hypothesis is, up to
  isomorphism, a $(V_\kappa, \in)$ at an inaccessible $\kappa$, with its universes at inaccessible cardinals below, is a
  partly mechanized argument (\cref{thm:univ-zermelo}); for the
  hypotheses of \cref{sec:univ:sem} no relation to inaccessible
  cardinals is proved, and their expected instances are a prediction.  Four questions
  about the levels are open (\cref{sec:univ:not}): whether a level
  without set-level totality derives a consistency sentence for ZFC
  through satisfaction relativized to a universe; one derived sentence,
  in place of a schema, saying that a universe satisfies every axiom of
  ZFC; whether the set calculus with the infinity package derives a
  chain sentence; and a tower indexed by the calculus's own numerals.
  For the type calculus with indexed universes
  (\cref{sec:tsets:tower}), it is open whether a universe's code is an
  element of that universe in the empty context without a model
  hypothesis, and the syntactic metatheory of the calculus
  (presupposition, a term model) is not mechanized.
\end{itemize}

\paragraph{What is known about \rga.}  None of the
facts recalled here measures \rga's consistency strength, and no
ordinal of \rga\ is claimed.  Three results of a separate session
(\isn{RGA\_Strength}, with its extension \isn{RGA\_Strength2}) are
these (classical).  The \emph{Veblen notation} names ordinals by codes
built from Veblen's functions $\varphi_\alpha$, with $\varphi_0(\beta) =
\omega^\beta$~\cite{veblen08continuous}, and the \emph{stage-indexed
omega model} reaches each truth of \rga's omega model at a stage
given by such a code.  Every closed theorem of \rga\ from no
hypotheses is true in the stage-indexed omega model at a stage whose
Veblen code lies below the code of $\omega^{\omega^\omega}$
(\isn{rga\_stage\_sound\_closed\_WWW}; the ordinal is the notation's
standard reading of the code, not a mechanized denotation).  That
bound is sharp for stages of truth: for every valid Veblen code
below the code of $\omega^{\omega^\omega}$ there is a closed theorem
of \rga\ from no hypotheses that is true in the stage-indexed omega
model at no stage below that code
(\isn{rga\_stage\_sup\_WWW}, in the session \isn{RGA\_Strength2}).  The
\emph{fast-growing functions} $F_\alpha$ of the L\"ob--Wainer
hierarchy~\cite{lob70hierarchies} are defined along the ordinals by iteration at successors
and diagonalization at limits.
\rga\ derives from no hypotheses the totality sentence $\forall n.\,
F(n)\,\jnat$ of a closed term $F$ whose recursion equations, derived
in \rga, are those of the fast-growing function at $\omega^2$, in the
variant with $F_{\alpha+1}(n) = F_\alpha^n(n)$ (\isn{rga\_Fw2\_total}; a
derivation in \rga; that $F$ computes that function is a classical
reading, and no HOL theorem says which function $F$ computes).  The
first two facts concern the stages of truth, and the third is one
derivation.  A bound from above on the functions that \rga\ derives
total is in the RGA paper's subsection ``Which Functions Are Derived
Total''~\cite{rga-paper}, on which \cref{sec:rimp:price} rests.  It
is stated against a family of fast-growing functions indexed by
Veblen terms.  The values of every closed term whose totality
sentence \rga\ derives are bounded by a function of the family at a
term in normal form below the term read as $\omega^\omega$ (theorem
``from above'', \isn{fgw\_tot\_bound}); the functions computed by such
closed terms are bounded by, and include, the functions of the
family at those terms (theorem ``the class'', \isn{fgw\_class}); and
no such closed term computes the diagonal function of the family
(theorem ``the diagonal function'', \isn{fgw\_D\_not\_tot}).

\section*{AI Contribution Statement}
\phantomsection\label{sec:ai}
\addcontentsline{toc}{section}{AI Contribution Statement}

This work was carried out with substantial assistance from Claude
models from Anthropic, working under the direction and review of the
human author.  The AI contributions include the mechanization of most
of the development this paper reports --- the interface of set
packages and the grounded set calculus with its package tags, the
translation of the coded classical calculus for ZF(C) and the Hilbert
simulation, the evaluation semantics with its ladder of hypotheses,
the hereditarily finite model and the class hypotheses, the recursive
enumerability of the calculus, the satisfaction term, the coded
checker for ZFC with its exactness theorems and the transfers of the
truth theories, the dependent type calculi with their comparison to
Smith's rules and their readings at sets and at machine codes, the
strict rule-implication and the host $\rgaRI$ with its extended certificate
evaluation, its soundness theorem and its controls, the type layer's
table of constants and the reading of the type calculus in that host,
the enumerability and non-recursiveness of the host's derivability,
and the proof-grounded frontier --- as well as independent adversarial audits
of the mechanized statements and the drafting of this paper's text.
The human author directed the research and the paper's structure,
chose the packages and the systems they form, decided the wording of
the claims that the audits flagged, reviewed and edited both proofs
and prose throughout, and bears sole responsibility for the paper's
claims, framing, and treatment of related work.  The collaboration is
documented in the project repository: working notebooks record the
development, the audits and the design decisions, and individual
commits carry explicit AI co-author attribution.  The formal results
themselves are machine-checked by Isabelle, whose kernel does not care
who wrote the proof script.

\bibliographystyle{plainurl}
\bibliography{logic}

\appendix
\crefalias{section}{appendix}
\crefalias{subsection}{subappendix}
\crefalias{subsubsection}{subsubappendix}

\section{The Hypotheses in Full}
\label{sec:app-hyp}

This appendix prints the hypotheses and locale assumptions that the
theorems of \cref{sec:tsets,sec:tcodes,sec:rimp,sec:pgfront} name, as generated
from the Isabelle sources.  A statement holds for every value of its
free variables.  In the generated text, postfix \textbf{N} and
\textbf{B} are the judgments that an expression is a number and that
it is decided, $\vdash$ is the host's entailment, a bold
$\mathbf{n}\,m$ is the numeral of $m$, and $\emptyset$ is the empty
context.

\paragraph{The fixed-point hypothesis.}  The core hypothesis is a
determinate fixed point of the evaluation over a structure with the
operations of the set packages; the full hypothesis adds an inductive
set.  Its consequences for the set calculus are in \cref{sec:price}.
\isastmt{gz-fpmodel-def}

\paragraph{The class-shaped hypothesis.}  Its core asks the class
principles of \cref{sec:price} at classes defined from membership and
the evaluation; the full form adds an inductive set.
\isastmt{gzcm-model2-def}

\paragraph{The full model.}  The strongest warrant of
\cref{sec:price}, which implies the two above.
\isastmt{full-zf-model-def}

\paragraph{The universe hypothesis.}  \Cref{thm:ts-univ} adds to the
fixed-point hypothesis (for the form without the natural numbers, to
its core form \isn{gz\_fpmodel\_core}) the Tarski truth, in the model, of the universe
formula at an environment $\eta$ whose variable $0$ is the universe;
the statements of that theorem print it as
\isn{gzf\_frm.gml\_psat mem $\eta$ gml\_uZ True} (resp.\ \isn{gml\_uZF},
the formula without the inductive member).

\paragraph{The host locale of the reading at codes.}  The two
assumptions of \cref{thm:tk-host}, on top of a calculus with \rga's
rules that admits discarding ill-formed hypotheses
(\isn{gcalc\_strip}).
\isastmt{gmk-host-axioms-def}

\paragraph{Hosts with arithmetic totality, and the omega assumption.}
The second instance of \cref{sec:tcodes} asks for \ati, and its value
and consistency results also for the omega assumption.
\isastmt{gma-host-def}
\isastmt{gma-omhost-axioms-def}

\paragraph{The unrestricted rule-implication of \cref{thm:pf-curry}.}  The
core locale (well-formedness, substitution, modus ponens) and the
introduction rule.
\isastmt{gpg-rimp-core-axioms-def}
\isastmt{gpg-rimp-axioms-def}

\paragraph{The table of extension constants.}  The four conditions of
\cref{sec:rimp:pkg} on a table at the numeral order: every constant is a code at least
$10$, above \rga's operators; the antecedent commutes with substitution
at every slot list of the constant's arity; at well-formed slots it is
well formed at the signature extended by the table; and the table
condition: at numeral slots the antecedent is guarded, in the sense of
the guard discipline of \cref{defi:app-rimp:gd}, for the constant's
rank and for its slot level, the value of its first slot.  The
soundness theorem needs a condition of this kind: by
\cref{thm:sri-bad}, data that meet the first three conditions alone can
give an inconsistent host.  The Isabelle predicate takes an order
package (\isn{slt}, \isn{sR}; \cref{def:sri-ord}) and has a fifth
condition, the accessibility condition, which holds at the numeral
order; the definition is printed in full in
\cref{defi:app-rimp:ord,defi:app-rimp:tab}.  The fourth condition is
displayed in the
form in which the host's facts use it, at any package.  In
\isn{sri\_tab\_scanI} the first premise asks that the comparisons of
the package be closed and well formed, the next three are the first
three conditions, and the last premise is
the condition of tables without self-mention (\isn{sri\_ok}: if every
extension constant in the slots has a rank below that of the constant
$k$, so has every extension constant in the antecedent), which implies
the table condition and which every table of this paper meets
(\cref{thm:sri-tab-lv}).
\isastmt{sri-sv-def}
\isastmt{sri-ante-gd}
\isastmt{sri-tab-scanI}

\paragraph{A sound extra step.}  The host locale \isn{sri\_host} adds
to a table an extra step $X$, asked only to be monotone in the proof
list and to preserve well-formedness at the extended signature (it also
fixes the list of side premises of Appendix~\ref{sec:app-rimp:param}, which no axiom
mentions):
\isastmtof{Hybrids-Paper-Statements:thm:sri-host-axioms-def}{sri\_host\_axioms\_def}
The soundness locale \isn{sri\_sound}, which is over the host with no side
premises (\isn{sri\_hostv0}; Appendix~\ref{sec:app-rimp:param}),
asks that the order package be valued (\cref{def:sri-ord}), as the
numeral order is (\cref{thm:sri-ord}), and that $X$ preserve truth for the extended certificate evaluation
(\isn{sri\_owsjt}): whenever $X$ concludes a judgment from a valid host
proof list each of whose judgments with well-formed hypotheses is true,
the conclusion is true.  With no extra step (\isn{sri\_noX}), as in
every instance of the paper, the condition on $X$ holds at every table
(\isn{sri\_sound\_noX}).
\isastmt{sri-sound-axioms-def}

\paragraph{The former-parametric interfaces.}  The reading of
\cref{sec:tcodes,sec:rimp:read} at an abstract former
$\mathit{imp}\;D\;x\;x'\;w\;\mathit{es}\;b$, stated over a calculus
with \rga's rules at a signature $W$ that extends \rga's syntax, with
discarding of ill-formed hypotheses and number induction at bodies
of the signature (\isn{rim\_kit}, \isn{gcalc\_sig\_nind}).  The
unguarded interface asks a substitution law for the former
(\isn{rim\_impS}), well-formedness at $W$, an introduction rule whose
premises are that the arguments $x$, $x'$, $w$ and every slot are
numbers and that the body follows from the domain's hypothesis
(\isn{rim\_hyp}), and modus ponens.
\isastmt{rim-host-top-axioms-def}
The guarded interface adds a guard $\mathit{adm}$ on domains, invariant
under substitution, and asks the introduction rule only at admitted
domains; the unguarded one is its instance at the trivial guard.
\isastmt{rim-host-axioms-def}

\paragraph{The computable tables.}  The hypotheses of
\cref{thm:sri-re}: membership in the constant set is primitive
recursive, and arity and antecedent agree on their domain (a constant
of the table; a slot list of its arity) with primitive recursive
functions on codes $\mathit{arC}$ and $\mathit{anteC}$.  No
computability is assumed of the rank function (the table condition
of \isn{sri\_tab} is assumed, through the parent locale, at any order
package; the facts proved through soundness are in the locale
\isn{sri\_tab\_rev}, which adds that the package is valued).
\isastmt{sri-tab-re-axioms-def}

\section{The Transcription of Smith's Rules}
\label{sec:app-smith}

The explicit transcription $\TTs$ and the literal transcription $\TTl$ are
generated from one rule table, read from the page images of Smith's
paper~\cite{smith84interpretation}, pages 731--736.  Where a printed
range marker is ambiguous, the text used is Martin-L\"of's 1984
rules~\cite{martin-lof84constructive}, the reprint of Smith's
reference for TT's rules; the earlier
printing of that reference was not consulted.
Each calculus has 87 rules: the 85 printed rule schemas (general rules
and contexts 13, $\Pi$ 8, $\Sigma$ 7, $+$ 10, identity 8, finite
types 7, natural numbers 10, universe 22) and two context rules that
are not printed.  The decisions follow; each is part of the
transcription, not of Smith's text.
\begin{enumerate}
\renewcommand{\theenumi}{(\alph{enumi})}
\renewcommand{\labelenumi}{\theenumi}
\item \emph{Assumptions become list contexts.}  Smith's judgments are
  made under assumptions in natural-deduction style, with discharge;
  here a context is a list of types, innermost first, and every
  judgment carries its whole context.  Context validity is a judgment
  of its own, with two unprinted rules: the empty context is valid, and
  a valid context extended by a type over it is valid.  The assumption
  rule is the full-context variable rule, the $i$-th assumption with
  its type lifted over the later ones.  Weakening is not a rule; it is
  admissible in the explicit calculus, as renaming along an insertion of
  assumptions (\isn{gms\_swk\_ren}).  Exchange is neither a rule nor
  shown admissible.  A hypothetical premise becomes a premise at the
  extended context.
\item \emph{Smith's convention as premises.}  Smith assumes that the
  type of an element conclusion is derivable (p.~732).  Every rule
  concluding an element or an element equation gets the premise that
  its conclusion's type is a type, except the assumption rule, where
  context validity supplies it.
\item \emph{Context premises.}  Every rule with no printed judgment
  premise gets the premise that its context is valid: the assumption
  rule, the formation and introduction rules of the finite types and
  of $\NT$, the universe's formation, the codes of the finite types and
  of $\NT$ with their reflexivity rules and decoding equations.
\item \emph{Motives: two calculi.}  Smith prints no premise that the
  motive of an elimination is a type.  The literal calculus follows the
  printed text.  The explicit calculus makes that premise explicit: it adds, in the 13 rules of the
  eliminations of $\Sigma$, $+$, identity ($J$) and the finite types
  and their equality rules, the premise that the motive is a type over
  its variable; in the rules of $\NT$ that premise is presupposed
  through the context of the step premise.  The explicit calculus derives
  only what the literal one derives (\isn{gms\_sderF\_lax}); whether the
  literal one derives more is not known.  Smith's $J$ has a motive over
  one variable, and its equality rule has the premise $a = b \in A$, as
  printed.
\item \emph{Schematic finite types.}  $N_n$, its elements $m_n$ for $m
  < n$, and its eliminator with a list of $n$ branches are schematic in
  the HOL numbers $n$ and $m$; the $n$ branch premises are one
  quantified premise.
\item \emph{Misprints and readings.}  (1) The right rule of
  $\Sigma$-introduction on p.~733 repeats the congruence of
  $\Sigma$-formation; it is \emph{replaced} by the pair congruence of
  Martin-L\"of's 1984 rules; no other printed rule is replaced.  (2) The
  equality rule of $N_n$ on p.~734 has one range marker for the whole
  rule; it is read with all $n$ branch premises and one conclusion for
  each $m < n$, the more demanding of the two readings.  (3) Two restatements
  later in the paper differ from the rule pages (symmetry on p.~744,
  $T$-formation on p.~751); the rule pages are followed.
\item \emph{Binding.}  The binding structure and the argument order of
  every form are the printed ones, in de Bruijn form.
\item \emph{The $\eta$ rule.}  It carries the unprinted side condition
  that the bound variable is not free in the function, by lifting.
\item \emph{Two sorts and junk.}  Types and objects are two datatypes.
  The datatypes contain expressions that are not Smith's (an element
  $m_n$ with $m \geq n$, an eliminator with a branch list of the wrong
  length); by inspection none is derivable as an element, which is not
  proved.
\item \emph{Nothing left out.}  No rule printed on pp.~731--736 is left
  out.  The rules printed as instances of reflexivity are kept as rules.
  Substitution is the printed one-assumption form with the discharged
  assumption last.  The explanations of meaning are not transcribed.
\item \emph{The universe flag.}  The universe-free calculi $\TTsn$ and
  $\TTln$ are a restriction made here, not
  a theory of Smith's paper.
\end{enumerate}
The Church-style variant $\TTa$ keeps every one of these decisions and
adds three of its own: the annotations ($\lambda$ carries its domain,
every eliminator its motive); the motive premises in every elimination
and its equality rules, the rules of $\NT$ included; and congruence
rules whose two sides may carry judgmentally equal annotations, as an
extra premise.  Nothing else changes (the theory \isn{GMS\_ASyntax},
items (A1)--(A4)).  Erasing the annotations maps each rule of
$\TTa$ to a rule of the explicit transcription (\isn{gmsa\_er\_sder}).

The correspondence of the rule table of $\Mc$ and $\Mu$ with Smith's,
after erasure, is rule by rule with five differences: uniqueness of
identity proofs replaces $J$, the two being interderivable at the
level of rules; the presupposition premises are explicit; substitution
is a rule along context morphisms, with functionality along equal
morphisms; there is no context-formation judgment, and the morphism
rules do not require valid contexts; the finite eliminator is one rule
schematic in $k$.  The 19 universe rules of $\Mu$ are Smith's rules
for $\UT$ and $\TdT{\cdot}$ up to notation, Smith's three reflexivity
instances aside.  This correspondence is a reading of the two tables,
not a theorem; the theorems are those of \cref{sec:tcalc:smith}.

\section{Sessions}
\label{sec:app-sessions}

The sessions behind every section of the paper, and the sessions of
the base development that hold results the paper cites, with their
parents in the session graph (the sessions of a \texttt{sessions}
clause, which the session may import from, follow a plus sign), the
number of entries of their \texttt{theories} lists in the session
file \texttt{hol/ROOT}, and their contents.
\begin{center}\footnotesize
\begin{longtable}{@{}>{\RaggedRight\arraybackslash}p{0.17\textwidth}%
  >{\RaggedRight\arraybackslash}p{0.19\textwidth}%
  >{\RaggedRight\arraybackslash}p{0.06\textwidth}%
  >{\RaggedRight\arraybackslash}p{0.50\textwidth}@{}}
\toprule
Session & Parent & Thys & What it holds\\
\midrule
\endhead
\multicolumn{4}{@{}l}{\emph{The set calculus (\cref{sec:base:sets,sec:gzf,sec:transl,sec:price,sec:adopt})}}\\
\isn{GZF\_HF} & \isn{OIGA} & 13 & the set interface of
  \cref{sec:base:sets}, its realization at the hereditarily finite
  codes of every calculus (\cref{thm:base-hf}), the replacement
  lemma; from the sets paper\\
\isn{GZF} & \isn{GZF\_HF} + \isn{OGA\_ZF} & 18 & the calculus
  (generated rule table), the named systems, the elementary
  properties, the translation of \zf\ and \zfc\ and its variants
  (\cref{sec:gzf,sec:transl})\\
\isn{GZF\_Sem} & \isn{GZF} & 17 & the evaluation semantics, the model
  hypotheses, soundness (generated), arithmetic truth
  (\cref{sec:price})\\
\isn{GZF\_HFM} & \isn{GZF\_Sem} + \isn{HOL-Library}, \isn{GZF} & 3 &
  Ackermann's model without infinity, consistency without
  infinity\\
\isn{GZF\_ClassM} & \isn{GZF\_Sem} + \isn{HOL-Library},
  \isn{GZF\_HFM} & 8 & the class hypotheses and the ladder\\
\isn{GZF\_RE} & \isn{GZF} & 12 & the step relation, its equivalence
  with the calculus, enumerability (\cref{thm:gzf-re}; partly
  generated)\\
\isn{GZF\_Hilbert} & \isn{GZF} & 3 & the Hilbert calculus and its
  simulation\\
\isn{GZF\_Sat} & \isn{GZF} & 41 & the satisfaction term, the Tarski
  equivalences, totality\\
\isn{GZF\_TC} & \isn{GZF\_Sat} & 9 & the code layer of the truth
  theories\\
\isn{GZF\_TC2} & \isn{GZF\_TC} & 6 & the satisfaction-class
  formulation SC$^+$\\
\isn{GZF\_TC3} & \isn{GZF\_TC2} & 29 & the unary truth theory TU\\
\isn{GZF\_TC\_RE} & \isn{GZF\_TC3} + \isn{GZF\_RE} & 2 & the
  proof-list forms of the transfers\\
\isn{GZF\_TC\_Hilbert} & \isn{GZF\_TC\_RE} + \isn{GZF\_Hilbert} & 3 &
  the Hilbert forms of the transfers\\
\isn{GZF\_ConZF} & \isn{IGA\_Fold\_Con} + \isn{GZF\_HF},
  \isn{OGA\_ZF}, \isn{GZF}, \isn{GZF\_Sat} & 35 & the checker
  framework at the coded calculus: rows, arms, the fold\\
\isn{GZF\_ConZF\_Exact} & \isn{GZF\_ConZF} & 13 & the node-guarded checker,
  the consistency sentence, exactness, the internal transfer\\
\isn{GZF\_SatAx} & \isn{GZF\_Sat} & 2 & the Tarski clauses of the
  satisfaction term as closed sentences (\cref{thm:adopt-clauses}) and
  their test theory (810 lines)\\
\multicolumn{4}{@{}l}{\emph{Universes (\cref{sec:univ,sec:tsets:tower})}}\\
\isn{GTG} & \isn{GML\_Univ} & 25 & the shift of a calculus by closed
  axioms, the chain sentences and the universe axiom, the levels and
  their packages, the level hypotheses and soundness, the tower
  elimination, relativization (decidedness, absoluteness, the axioms
  of \zfc\ inside a universe, the levels' sentences), universes of a
  structure as Tarski models, the hereditarily finite non-instance and
  the non-derivability at level~$0$, four test theories
  (\cref{sec:univ:levels,sec:univ:inside,sec:univ:sem,sec:univ:nonder};
  8,381 lines)\\
\isn{GTG\_Con} & \isn{GZF\_ConZF\_Exact} + \isn{GZF\_Sem},
  \isn{GZF\_HFM}, \isn{GZF\_ClassM}, \isn{GML\_Sets}, \isn{GML\_Univ},
  \isn{GTG} & 4 & the extended table, the consistency sentence at a
  level, the completeness direction and the reading half of exactness,
  non-vacuity, a test theory (\cref{sec:univ:con}; 707 lines)\\
\isn{GMT\_Sets} & \isn{GTG} & 15 & the type calculus with indexed
  universes (generated rule table), bounds and finite support, the
  embedding of $\Mu$, the scoping invariant, the reading at sets, the
  tuple of universes and the opened tower, the reduction to a level,
  consistency under the level hypotheses, the unconditional case,
  self-membership, three test theories (\cref{sec:tsets:tower}; 5,494
  lines, about 2,000 of them generated)\\
\isn{Hybrids\_One} & \isn{GTG\_Con} + \isn{GZF\_Sem}, \isn{GML\_Sets},
  \isn{GTG}, \isn{GMT\_Sets} & 1 & the results of the set side
  restated at one system, \hga, the set calculus with all five packages at
  the level with the universe axiom (\cref{thm:one}); every proof
  composes facts of the sessions above\\
\multicolumn{4}{@{}l}{\emph{The type calculi and the strict rule-implication (\cref{sec:tcalc,sec:tsets,sec:tcodes,sec:rimp,sec:pgfront})}}\\
\isn{RGA\_AppMach} & \isn{OIGA} & 9 & the applicative machine: iteration,
  the stack machine with its frame law, values, the table with twelve
  head classes, the closure row\\
\isn{RGA\_DFrag} & \isn{RGA\_AppMach} & 5 & the data fragment of the
  sets paper\\
\isn{GML\_Sets} & \isn{GZF\_ClassM} + \isn{GZF\_HFM} & 25 & the
  calculi $\Mc$, $\Mfin$ (generated rule table), derived rules,
  presupposition, the generic layer, the formers at sets, the instance,
  the consistency theorems of \cref{sec:tsets}, Smith's two-valued
  interpretation (\cref{thm:tc-phi})\\
\isn{Hybrids\_Zermelo} & \isn{GML\_Univ} + \isn{GZF\_Sem}, \isn{GTG},
  \isn{GZF\_HFM} & 4 & ordinals, ranks and levels in an instance of
  the full model hypothesis; its ordinals a regular, uncountable,
  strong-limit cardinal; universes as levels
  (\cref{thm:univ-zermelo})\\
\isn{GML\_Univ} & \isn{GML\_Sets} & 14 & $\Mu$, $\Mufin$, the universe
  at sets, \cref{thm:tc-peano4,thm:ts-univ}\\
\isn{GML\_Smith} & \isn{GML\_Univ} & 26 & the explicit and literal
  transcriptions $\TTs$, $\TTl$, the variant $\TTa$, the comparisons of
  \cref{sec:tcalc:smith}, the two-valued interpretation of the
  transcriptions without universe rules (\cref{thm:tc-phi-smith}) and
  its test theory\\
\isn{GML\_TM} & \isn{GML\_Smith} & 8 & the term model of
  \cref{sec:tcalc:tm}: the weak-head step and evaluation, the relations
  and their closure theorem, the model as a target of the comparison
  interface, the direct reading of the explicit transcription, the
  simulations, the headlines (\cref{thm:tc-tm-eval,thm:tc-tm-con,thm:tc-tm-smith})
  and their test theory\\
\isn{GML\_Codes} & \isn{GML\_Smith} + \isn{RGA\_DFrag} & 27 & closure
  conversion, the relations, the host locale, the former-parametric
  interfaces \isn{rim\_host} and \isn{rim\_host\_top} over a signature
  extension of \rga's syntax, the guard-parametric calculus, the first
  instance (\cref{sec:tcodes:rga}), the quantified totality sentence
  (\cref{thm:tk-totall})\\
\isn{GML\_Codes\_ATI} & \isn{GML\_Codes} & 5 & the second instance
  (\cref{sec:tcodes:ati})\\
\isn{GML\_PG} & \isn{GML\_Codes\_ATI} & 9 & the type calculus without
  $\NT$ at the hereditarily finite sets, Curry, the numeral value in
  \rga, the controls, the first step of the infinity exclusion, the
  interpretation of the set calculus without infinity, a statement
  check of the former-parametric interface against the first two
  instances\\
\isn{RGA\_SRI} & \isn{RGA} & 31 & the strict rule-implication over a
  table $T$ of extension constants: the guard discipline, the order package and the numeral order, the tables and the host \rgaRI, the extended certificate evaluation, completeness, the
  level laws and the agreement with the level table of tables without
  self-mention, soundness and its corollaries, the certificate-only
  evaluation and the equivalence of the soundness conditions, the
  bridges to \rga, the
  checks (the empty, one-constant and two-rank tables, the Curry
  fixed point, data without a table condition that derive $0 = 1$)
  (\cref{sec:rimp:pkg,sec:rimp:eval}); seven theories and the rule
  lemmas of RK\_Host are produced by scripts
  (\cref{sec:app-artifact})\\
\isn{GML\_SRI} & \isn{GML\_PG} + \isn{RGA\_SRI}, \isn{GML\_Codes} &
  11 & the type-layer table $\Tm$ and its host \rgaRIM, the reading of $\Mc$ in it,
  values, the quantified totality sentences (\cref{thm:grk-total}) and
  the test theory of both totality sentences,
  consistency, the Curry fixed point at the former, an
  example, the identity of three statements with those of
  \cref{thm:tk-codeval-rga,thm:tk-conT} at \oga (\cref{sec:rimp:read,sec:rimp:val})\\
\isn{GML\_SRI\_RE} & \isn{GML\_SRI} + \isn{GZF\_RE}, \isn{IGA\_PGSem}
  & 24 & the computable tables, primitive recursion of the step
  relation, enumerability, the universal table and the simulation into
  it, the bivalence gap and the totality rule, non-recursiveness and
  the schema of \cref{thm:rga-rosser} at the hosts (\cref{thm:sri-rosser}), the
  type-layer table as a computable table, the separations, the reading
  of $\Mc$ in the universal host (\cref{sec:rimp:comp}); RKR\_Rows and
  RKG\_Dec are generated by the scripts of its \texttt{tools}
  directory\\
\isn{GML\_SRI\_Diag} & \isn{GML\_SRI} + \isn{RGA\_FastGrow},
  \isn{GML\_TM} & 7 & the diagonal term of $\Mc$, its typing and its
  equations at numerals, its values in the term model, the numeral
  instances and the omega-model truth of the totality sentence of its
  compiled code, the machine value at numerals, the non-derivability
  of that sentence in \rga\ and its corollaries
  (\cref{sec:rimp:price}), and the test theory \isn{GMD\_Check}\\
\isn{SIGA\_Meta} & \isn{SIGA\_Univ} + \isn{RGA\_SRI}, \isn{SIGA\_Base},
  \isn{SIGA\_Veblen}, \isn{GML\_SRI\_RE} & 7 & of the companion paper
  on the strict rule-implication: the predicate \isn{sgm\_pg} of
  proof-grounded hosts, its equivalence with soundness at primitive
  recursive steps, and the proof-groundedness of \rga\ and \iga\ in
  that form (\cref{sec:base:cat})\\
\isn{SIGA\_Meta\_Host0} & \isn{SIGA\_Meta} & 1 & the host with no extra
  step is proof-grounded at every table computable on codes with a
  valued order package, and at the type-layer table
  (\cref{thm:sri-pgh})\\
\isn{PG\_Frontier} & \isn{IGA\_WType} & 10 & the adoption systems'
  certificate semantics, their primitive recursive step relations and
  enumerable theorems, the code families at the hereditarily
  enumerated core\\
\isn{Hybrids\_ATI} & \isn{GML\_PG} + \isn{GZF\_Sat}, \isn{GTG},
  \isn{IGA\_PGSem}, \isn{GZF\_RE}, \isn{RGA\_Paper\_Facts} & 6 &
  arithmetic totality as a derived rule of the set calculus with
  infinity, number induction and foundation, at every level
  (\cref{thm:gzf-ati}); such a calculus contains \oga's derivations
  (\cref{thm:one-oga}); no certificate evaluation makes every theorem
  of such a calculus true (\cref{thm:one-not-pg}), nor every theorem
  of \oga\ (\cref{thm:oga-not-pg}); the rule is not
  admissible at the tag sets inside $\{\PNind, \PFound\}$
  (\cref{rem:gzf-ati-sep}); and the test theories \isn{HAT\_Check}
  and \isn{HAT\_OGA\_Check}\\
\multicolumn{4}{@{}l}{\emph{Sessions of the base development that hold cited results}}\\
\isn{GD} & \isn{HOL} + \isn{HOL-Library} & 2 & the step-function
  notions \isn{renp} and \isn{recs} and the diagonal set \isn{diagK}
  (theories loaded through its entry \isn{All})\\
\isn{RGA} & \isn{Recursion} & 17 & \rga, its omega model, the
  generic calculi, the certificate-grounded semantics and its generic
  consequences, non-recursiveness of sets containing \rga's theorems
  and no contradictory pair (\cref{thm:rga-rosser}; theory
  \isn{RGA\_Rosser\_Sep}) and its test theory\\
\isn{OGA} & \isn{RGA} & 46 & \oga\ and its omega-soundness\\
\isn{OGA\_ZF} & \isn{OGA\_GCore} & 8 & the coded \zf\ and \zfc\
  calculus (\isn{ZF\_Calculus})\\
\isn{IGA\_PGSem} & \isn{OIGA} & 3 & \iga's certificate semantics; no
  sound certificate-grounded evaluation for a calculus with \ati\ under
  the hypotheses of \isn{ati\_cert\_unsound}\\
\isn{RGA\_Paper\_Facts} & \isn{OGA} & 1 & at some non-halting index
  \rga\ does not derive the never-halts universal decided
  (\isn{rga\_ouniv\_not\_decided}; cited in \cref{rem:gzf-ati-sep})\\
\isn{IGA\_Univ} & \isn{IGA\_Fold\_Con} & 10 & universes over \iga;
  among them the fact that \iga\ with a bivalent truth term is not
  omega-sound (\isn{up\_itb\_not\_omega\_sound})\\
\isn{RGA\_Adopt} & \isn{RGA\_Reflect} & 1 & \rgaP\ and its
  consistency sentences\\
\isn{IGA\_Adopt} & \isn{IGA\_Checker} & 1 & \igaP\ and its
  consistency sentences\\
\isn{IGA\_Goedel} & \isn{IGA\_Adopt} & 4 & G\"odel's second theorem
  for \iga\\
\isn{PG\_Sets} & \isn{IGA\_Adopt} + ten sessions & 3 & the
  rule-by-rule soundness of \rga\ (\isn{pg\_rga\_gsem\_sound},
  \cref{sec:base:cat}) and the absence of fictions\\
\isn{PG\_Extract} & \isn{OGA\_Goedel2} + \isn{IGA\_Closing} & 1 &
  \oga's failure of the witness property\\
\isn{RGA\_Strength} & \isn{IGA} & 6 & the stage bound for \rga's
  closed theorems and the totality sentence at $\omega^2$ cited in
  \cref{sec:concl}, and their test theory\\
\isn{RGA\_FastGrow} & \isn{RGA\_FunCtl} & 10 & of the RGA
  paper~\cite{rga-paper}: the fast-growing family, the class of the functions that
  \rga\ derives total by closed terms, the diagonal function and its
  terms (cited in \cref{sec:rimp:price})\\
\multicolumn{4}{@{}l}{\emph{The statement sessions}}\\
\isn{Hybrids\_Paper\_Statements} & \isn{GTG\_Con} + 32 sessions (below) & 1 & the
  generated statements of \texttt{snips.tex}\\
\bottomrule
\end{longtable}
\end{center}
The \texttt{sessions} clause of \isn{Hybrids\_Paper\_Statements} lists
\isn{GZF\_Sem}, \isn{GZF\_HFM}, \isn{GZF\_ClassM}, \isn{GML\_Sets},
\isn{GML\_Univ}, \isn{GML\_Smith}, \isn{GML\_Codes},
\isn{GML\_Codes\_ATI}, \isn{GML\_PG}, \isn{GZF\_ConZF\_Exact},
\isn{GZF\_Sat}, \isn{GZF\_TC}, \isn{GZF\_TC2}, \isn{GZF\_TC3},
\isn{GZF\_RE}, \isn{GZF\_TC\_RE}, \isn{GZF\_Hilbert},
\isn{GZF\_TC\_Hilbert}, \isn{GML\_TM}, \isn{PG\_Frontier},
\isn{RGA\_Adopt}, \isn{IGA\_Adopt}, \isn{PG\_Extract}, \isn{RGA\_SRI},
\isn{GML\_SRI}, \isn{GML\_SRI\_RE}, \isn{GTG}, \isn{GMT\_Sets},
\isn{GZF\_SatAx}, \isn{SIGA\_Meta\_Host0}, \isn{Hybrids\_One} and
\isn{GML\_SRI\_Diag}.  The statement session proves and defines nothing; it
prints the mechanized statements that the paper displays.  Its one
theory has a section for each group of results and a last section
that prints every locale fact in locale form together with the
definitions of the locale predicates.  In the printed statements, a
constant of \rga's syntax locale \isn{rga\_syntax} (a term constructor
such as \isn{trmNat}, the well-formedness predicate \isn{wft}, or a
constant that a later theory defines in that locale, such as
\isn{gzf\_ent}) carries the prefix \isn{rga.}, as \rga's other
constants do; in the sources its name is qualified by the locale,
as in the table of \cref{sec:app-results} (\isn{rga\_syntax.gzf\_ent}),
and inside the context of a locale that includes the syntax it is
printed without a prefix.  The line counts given for the
four sessions of \cref{sec:univ,sec:tsets:tower,thm:adopt-clauses}
are those of their theory files at the writing.

\section{Results and Their Isabelle Names}
\label{sec:app-results}

Every result of \cref{sec:base:hf,sec:base:cat}, of
\cref{sec:gzf,sec:transl,sec:price,sec:adopt,sec:univ,sec:tcalc,sec:tsets,sec:tcodes,sec:rimp,sec:pgfront}
and of \cref{sec:table:one}
with its Isabelle names, its session, its viewpoint and its status.
A row gives the result's title; it lists the facts whose statements
are generated for the result (printed at the theorem, with its proof,
or in \cref{sec:app-stmts}) and the further facts that its text or its names line gives.  ``Classical'' is a HOL theorem; ``classical;
host'' marks a HOL theorem each of whose instances is a derivation in
the system that the theorem names (the host; in the block of the set
calculus, mostly the set calculus itself); ``definition'' is a locale,
a predicate or a datatype.  The status is a property of the fact in
the artifact.  ``Audited'' marks a fact that an independent reading
has checked against the sources: with test theories of its own for
the sessions of the set calculus, of the readings at sets and at codes
in \rga\ and in hosts with \ati, and of the frontier, and by reading
the sources alone, without a build, for the others; ``mechanized'' marks a fact proved in Isabelle/HOL and
checked at build time that no independent reading has checked (in
the blocks of the set calculus and of \cref{sec:rimp}, a fact added to
its session after that reading); ``trunk definitions'' marks
definitions of the base development (\isn{GD}, \rga) that the
companion papers use and that no independent reading of this paper's
sessions has checked.  For the rows of
\cref{thm:tc-phi,thm:tc-phi-smith,thm:tk-totall,thm:grk-total,thm:rga-rosser},
of the term model (\cref{thm:tc-tm-eval,thm:tc-tm-con,thm:tc-tm-smith}),
of \cref{thm:adopt-clauses}, of \cref{sec:univ}, of
\cref{sec:tsets:tower}, of \cref{thm:one}, of \cref{thm:sri-pgh}, of
\cref{sec:rimp:price} and of \cref{sec:pgfront:ati}
the independent reading was of the sources alone, without a build.  Names are given as in the sources, with locale
prefixes dropped, except in the blocks of the set calculus and of
\cref{sec:rimp}, where each name carries its locale or context (none
for a global fact or definition) and the session column also names
the theory.
\begingroup\footnotesize
\begin{longtable}{@{}>{\RaggedRight\arraybackslash}p{0.24\textwidth}%
  >{\RaggedRight\arraybackslash}p{0.30\textwidth}%
  >{\RaggedRight\arraybackslash}p{0.13\textwidth}%
  >{\RaggedRight\arraybackslash}p{0.11\textwidth}%
  >{\RaggedRight\arraybackslash}p{0.10\textwidth}@{}}
\toprule
Result & Isabelle names & Session & Label & Status\\
\midrule
\endhead
\multicolumn{5}{@{}l}{\emph{The set calculus (\cref{sec:base:hf,sec:gzf,sec:transl,sec:price,sec:adopt})}}\\
\cref{thm:base-hf}: The set packages at the hereditarily finite codes & the sublocale \isn{hfR} of \isn{gcalc} and
  the sublocale \isn{hfA} of \isn{gcalc\_ati} &
  GZF\_HF (HF\_Inst, HF\_InstB) & classical & mechanized\\
\cref{def:gzf}: The grounded set calculus & \isn{gzf\_pkg}, \isn{rga\_syntax.gzf\_ent} &
  GZF (GZF\_Calc) & definition & audited\\
the named systems & \isn{gzf\_base}, \isn{gzf\_full},
  \isn{gzf\_minus} & GZF (GZF\_Calc) & definition & audited\\
\cref{thm:gzf-mono}: Monotonicity in the tags, and \rga\ is contained & \isn{rga\_syntax.gzf\_ent\_mono};
  \isn{rga\_syntax.gzf\_rga\_embed} & GZF (GZF\_Calc; GZF\_Sanity) &
  classical & audited\\
\cref{thm:gzf-pure}: Pure formulas are decided under set-level totality & \isn{rga\_syntax.gzf\_pure\_fm\_decided} &
  GZF (GZF\_Sanity) & classical & audited\\
\cref{thm:gzf-re}: Derivability is by proof lists and is enumerable & \isn{rga.gzf\_ent\_iff\_entails};
  \isn{gzf\_ent\_re} & GZF\_RE (GZRE\_Equiv; GZRE\_RE) & classical &
  audited\\
\cref{thm:transl-embed}: Well-formed proofs of \zfc\ translate into the set calculus & \isn{rga\_syntax.gzf\_zf\_embed},
  \isn{rga\_syntax.gzf\_zf\_embed\_closed} & GZF
  (GZF\_\allowbreak Embed\_\allowbreak Systems) & classical & audited\\
\cref{cor:transl-con}: A contradiction of the source gives one of the set calculus &
  \isn{rga\_syntax.gzf\_zf\_consistency\_transfer},
  \isn{rga\_syntax.gzf\_base\_zf\_consistency\_transfer},
  \isn{rga\_syntax.gzf\_full\_zf\_consistency\_transfer} & GZF
  (GZF\_\allowbreak Embed\_\allowbreak Systems) & classical & audited\\
\cref{thm:transl-fin}: A contradiction of the source without infinity gives one of the set calculus &
  \isn{rga\_syntax.gzf\_zf\_consistency\_transfer\_fin} & GZF\_HFM
  (HFM\_Con) & classical & audited\\
\cref{thm:transl-dec}: Translation without set-level totality, at a class of decided formulas & \isn{gzfW\_D.gz\_zf\_embed\_dec} & GZF
  (GZF\_\allowbreak Embed\_\allowbreak Variants) & classical & audited\\
\cref{thm:transl-hf}: \zf\ without infinity in \oga, at the hereditarily finite sets & \isn{oga.gz\_zf\_embed\_hf\_oga} & GZF
  (GZF\_\allowbreak Embed\_\allowbreak Variants) & classical; host & audited\\
\cref{thm:transl-hilbert}: The Hilbert calculus & \isn{rga\_syntax.gxh\_simulation},
  \isn{rga\_syntax.gxh\_contra\_simulation};
  \isn{rga.gxh\_zf\_consistency} & GZF\_Hilbert (GXH\_Sim);
  GZF\_TC\_\allowbreak Hilbert (GXTH\_Transfer) & classical & audited\\
the hypotheses (\cref{sec:price:hyp}) & \isn{full\_zf\_model};
  \isn{gz\_fpmodel}; \isn{gzcm\_model2} & GZF\_Sem (GZS\_Hyp;
  GZS\_Bundle); GZF\_ClassM (GZCM\_Tier2) & definition & audited\\
\cref{thm:price-ladder}: The ladder of hypotheses & \isn{gzf\_eval.gz\_wmodel\_of};
  \isn{gzf\_eval.gzcm\_inst1}; \isn{gzcm\_model1.gzcm\_tier2};
  \isn{gzcm\_model2.gzcm\_fpmodel} & GZF\_Sem (GZS\_Bundle);
  GZF\_ClassM (GZCM\_Inst; GZCM\_Tier1; GZCM\_Tier2) & classical &
  audited\\
\cref{thm:price-sound}: No contradiction under the model hypotheses & \isn{gzf\_eval.gzf\_sound};
  \isn{gz\_fpmodel.gzf\_sound\_A}; \isn{gzcm\_model2.gzcm\_sound2} &
  GZF\_Sem (GZS\_Sound); GZF\_ClassM (GZCM\_Tier2) & classical &
  audited\\
\cref{thm:price-arith}: Truth of the derived sentences of arithmetic, under the full model hypothesis & \isn{gzf\_eval.gzf\_arith\_true} & GZF\_Sem
  (GZS\_Arith) & classical & audited\\
\cref{thm:price-hf}: Ackermann's coding is a model without infinity & \isn{hf\_model\_core}, \isn{hf\_no\_inf};
  \isn{hf\_not\_wmodel} & GZF\_HFM (HFM\_Nat; HFM\_Con) & classical &
  audited\\
\cref{thm:price-fin}: No contradiction without infinity & \isn{rga\_syntax.gzf\_fin\_consistent},
  \isn{rga\_syntax.zf\_fin\_wf\_consistent} & GZF\_HFM (HFM\_Con) &
  classical & audited\\
\cref{thm:price-rga}: The set calculus at tag sets within $\{\PNind, \PFound\}$ is interpreted in every calculus with \rga's rules & \isn{gcalc.gpg\_hf\_interp},
  \isn{gcalc.gpg\_hf\_rel\_consistent} & GML\_PG (GPG\_HFInt) &
  classical; host & audited\\
\cref{thm:adopt-tarski}: The satisfaction term agrees with the translation & \isn{sat\_gzf.sat\_tarski} & GZF\_Sat
  (SAT\_Tarski) & classical & audited\\
\cref{thm:adopt-tot}: Satisfaction is decided & \isn{sat\_gzf\_tot.sat\_TOT} & GZF\_Sat
  (SAT\_ZFTot) & classical; host & audited\\
\cref{thm:adopt-con}: The set calculus derives the consistency sentence of the \zfc\ checker & \isn{cz\_tblZFCS\_ConE\_at},
  \isn{cz\_tblZFCS\_ConE\_full} & GZF\_ConZF\_\allowbreak Exact (CX\_Strict) &
  classical; host & audited\\
\cref{thm:adopt-con-fin}: The consistency sentence of the checker without the infinity row & \isn{cz\_tblFinCS\_ConE\_at} &
  GZF\_ConZF\_\allowbreak Exact (CX\_Strict) & classical; host & audited\\
\cref{thm:adopt-exact}: The checker and its consistency sentence are exact & \isn{rga.cz\_chkS\_complete};
  \isn{rga.cz\_tblS\_accept\_iff}, \isn{rga.cz\_tblZFCS\_accept\_iff},
  \isn{rga.cz\_tblZFCS\_true\_iff} & GZF\_ConZF\_\allowbreak Exact (CX\_ComplS;
  CX\_ExactS) & classical & audited\\
the general truth reading (\cref{sec:adopt:exact}) &
  \isn{rga.cz\_ConOf\_true\_iffG} & GZF\_ConZF\_\allowbreak Exact (CX\_ExactS) &
  classical & audited\\
\cref{cor:adopt-internal}: A second route from a contradiction of the source & \isn{rga\_syntax.cz\_zf\_transfer\_internalS}
  & GZF\_ConZF\_\allowbreak Exact (CX\_ExactS) & classical & audited\\
\cref{thm:adopt-truth}: A contradiction of SC$^+$ or TU gives one of the set calculus & \isn{rga\_syntax.tc\_SC\_consistency\_transfer};
  \isn{rga\_syntax.tu\_truth\_consistency\_transfer} & GZF\_TC2
  (TC\_Main); GZF\_TC3 (TU\_Main) & classical & audited\\
\cref{thm:adopt-clauses}: The compositional clauses of satisfaction & \isn{sat\_gzf\_tot.zsx\_ax\_In\_at}, \ldots,
  \isn{sat\_gzf\_tot.zsx\_ax\_Tarski\_at}; \isn{zsx\_ax\_In},
  \isn{zsx\_ax\_Eq}, \isn{zsx\_ax\_Neg}, \isn{zsx\_ax\_Or},
  \isn{zsx\_ax\_All}, \isn{zsx\_ax\_Tarski}; \isn{zsx\_ax\_closed},
  \isn{zsx\_ax\_W}; the sentences \isn{satx\_axIn}, \isn{satx\_axEq},
  \isn{satx\_axNeg}, \isn{satx\_axOr}, \isn{satx\_axAll},
  \isn{satx\_axTarski} & GZF\_SatAx (SATX\_Clauses) & classical; host;
  definition & audited\\
\multicolumn{5}{@{}l}{\emph{Universes for the set calculus (\cref{sec:univ})}}\\
\cref{def:univ-levels}: The levels & \isn{gtg\_lv}, \isn{gtg\_le},
  \isn{rga\_syntax.gtg\_ax}, \isn{rga\_syntax.gtg\_ent},
  \isn{rga\_syntax.gtg\_ent\_iff}; \isn{gset\_ops.gtg\_T},
  \isn{gset\_ops.gtg\_A} & GTG (GTG\_Ent; GTG\_Ax) & definition &
  audited\\
\cref{thm:univ-wrap}: Level~$0$ is the set calculus, and the levels are monotone & \isn{rga\_syntax.gtg\_zero\_eq},
  \isn{rga\_syntax.gtg\_of\_gzf}, \isn{rga\_syntax.gtg\_mono}; the
  package facts \isn{gtg\_gcalc\_sig}, \ldots, \isn{gtg\_gzfW};
  \isn{gml\_pib.gtg\_T\_mono}, \isn{gml\_pib.gtg\_A\_T},
  \isn{gml\_pib.gtg\_A\_rule}; \isn{rga\_syntax.gtg\_ent\_zf\_inf} & GTG
  (GTG\_Ent; GTG\_Ax; GTG\_Inst) & classical (the last four: host) &
  audited\\
\cref{thm:univ-dec} (Relativized formulas are decided) and the absoluteness facts &
  \isn{gml\_pib.gtg\_rz\_dec}; \isn{gml\_pib.gtg\_zd0\_abs4},
  \isn{gml\_pib.gtg\_Univ0\_down}; \isn{rga\_syntax.gtg\_rz} & GTG
  (GTG\_RelDec; GTG\_RelAbs; GTG\_RelDown; GTG\_RelSyn) & classical;
  host; definition & audited\\
\cref{thm:univ-zfc}: A universe satisfies the axioms of \zfc, relativized to it & \isn{gtg\_pibC.gtg\_univ\_zfc},
  \isn{gml\_pib.gtg\_rel\_rep}, \isn{gtg\_pibCh.gtg\_rel\_ac};
  \isn{gtg\_pibF.gtg\_univ\_zf}; \isn{rga\_syntax.gtg\_zfax},
  \isn{rga\_syntax.gtg\_zfcax}; \isn{rga\_syntax.gtg\_pibC\_ent} & GTG
  (GTG\_RelAC; GTG\_RelRep; GTG\_RelZF; GTG\_RelSyn) & classical; host;
  definition & audited\\
\cref{thm:univ-top}: At the levels $n \geq 1$, each axiom instance is satisfied by some universe & \isn{rga\_syntax.gtg\_ent\_top\_models\_c},
  \isn{rga\_syntax.gtg\_ent\_univ\_models\_c};
  \isn{gml\_pib.gtg\_T\_rel\_gen}, \isn{gml\_pib.gtg\_T0\_rel\_gen};
  \isn{rga\_syntax.gtg\_cRM} & GTG (GTG\_RelAC; GTG\_RelTow) &
  classical; host; definition & audited\\
the level hypotheses (\cref{sec:univ:sem}) & \isn{gtg\_chain},
  \isn{gtg\_axA}, \isn{gtg\_modelN}, \isn{gtg\_modelN\_core},
  \isn{gtg\_modelA}; \isn{gtg\_modelN\_0}, \isn{gtg\_modelA\_N},
  \isn{gzf\_evalA.gtg\_chain\_1\_iff} & GTG (GTG\_Sem) & definition;
  classical & audited\\
\cref{thm:univ-sound}: No contradiction under the level hypotheses & \isn{gtg\_modelN.gtg\_sound},
  \isn{gtg\_modelN.gtg\_ent\_gzJW},
  \isn{rga\_syntax.gtg\_consistent\_N},
  \isn{rga\_syntax.gtg\_consistent\_A},
  \isn{rga\_syntax.gtg\_zero\_fin\_consistent};
  \isn{rga\_syntax.gtg\_consistent\_N\_fin},
  \isn{gtg\_modelN.gtg\_arith\_true} & GTG (GTG\_Sem) & classical &
  audited\\
\cref{thm:univ-zermelo}: Instances of the full model hypothesis are cumulative hierarchies & \isn{full\_zf\_model.zqc\_full},
  \isn{full\_zf\_model.zqc\_full\_slim},
  \isn{zf\_model\_core.zqc\_slim\_any},
  \isn{full\_zf\_model.zqc\_universe},
  \isn{full\_zf\_model.zqc\_chainN},
  \isn{full\_zf\_model.zqc\_axA\_levels},
  \isn{full\_zf\_model.zqc\_axA};
  \isn{full\_zf\_model.zqc\_uZ\_gu} & Hybrids\_Zermelo (ZQC\_Bridge) &
  classical & audited\\
\cref{thm:univ-true}: Under the fixed-point hypothesis without infinity, a universe is a Tarski model of the \zfc\ family & \isn{gz\_fpmodel\_core.gtg\_univ\_zfc\_true},
  \isn{gz\_fpmodel\_core.gtg\_chain\_top\_zfc};
  \isn{gz\_fpmodel\_core.gtg\_univ\_zf\_true},
  \isn{gz\_fpmodel\_core.gtg\_ac\_true}, \isn{gtg\_zv} & GTG
  (GTG\_RelACSem; GTG\_RelZFSem; GTG\_RelSem) & classical; definition &
  audited\\
\cref{thm:univ-nonder}: No universe without infinity & \isn{gtg\_hf\_no\_univF},
  \isn{gtg\_zero\_fin\_not\_T}, \isn{gtg\_zero\_fin\_not\_A},
  \isn{gtg\_zero\_fin\_not\_exUF} & GTG (GTG\_HF; GTG\_HFZero) &
  classical & audited\\
\cref{thm:univ-con}: The \zfc\ checker's consistency sentence with the level's axiom as a row & \isn{rga\_syntax.gtg\_ConZFC\_T},
  \isn{rga\_syntax.gtg\_ConZFC\_T\_le}, \isn{rga\_syntax.gtg\_ConZFC\_A};
  \isn{cz\_zfa.gtgc\_ConE\_fin}, \isn{cz\_zfa\_inf.gtgc\_ConE};
  \isn{rga.gtgc\_tbl} & GTG\_Con (GTGC\_Con) & classical; host;
  definition & audited\\
\cref{thm:univ-con-nv}: The extended checker accepts every proof of a contradiction of its source & \isn{rga.gtgc\_accept\_badE},
  \isn{rga\_syntax.gtg\_ConZFC\_T\_nonvac},
  \isn{rga\_syntax.gtg\_ConZFC\_A\_nonvac}; \isn{rga.gtgc\_crows},
  \isn{rga.gtgc\_crows\_exact} & GTG\_Con (GTGC\_Compl) & classical &
  audited\\
\cref{thm:one}: One system & \isn{hyb1\_full\_recs\_UNIV};
  \isn{rga\_syntax.hyb1\_rga}, \isn{rga\_syntax.hyb1\_zfc},
  \isn{rga\_syntax.hyb1\_ConS}, \isn{rga\_syntax.hyb1\_ConUA},
  \isn{rga\_syntax.hyb1\_types}; \isn{rga.hyb1\_sound},
  \isn{gzf\_eval.hyb1\_sound\_full} & Hybrids\_One (Hybrids\_One) &
  classical & audited\\
what stays undecided in \hga (the text after \cref{thm:one}) &
  \isn{rga.rga\_liar\_lem\_explosive}, \isn{rga.omv\_liar\_unvalued} &
  RGA (RGA\_Paradox, RGA\_Omega\_Gradient) &
  classical; the composition is not stated as one theorem & mechanized (the steps)\\
\multicolumn{5}{@{}l}{\emph{The type calculi (\cref{sec:tcalc})}}\\
the calculi & \isn{gml\_derF}, \isn{gml\_der}, \isn{gml\_der\_fin},
  \isn{gml\_uderF}, \isn{gml\_uder}, \isn{gml\_uder\_fin} & GML\_Sets,
  GML\_Univ & definition & audited\\
\cref{thm:tc-eqsub}: Equal elements give equal instances of a type family & \isn{gml\_der\_eqSubTy} & GML\_Sets & classical & audited\\
\cref{thm:tc-pres}: Presupposition & \isn{gml\_der\_pres}, \isn{gml\_uder\_pres} &
  GML\_Sets, GML\_Univ & classical & audited\\
sanity derivations & \isn{gml\_ex\_rec}, \isn{gml\_ex\_eta},
  \isn{gml\_uex\_large} & GML\_Sets, GML\_Univ & classical & audited\\
\cref{thm:tc-peano4}: Peano's fourth axiom with a universe & \isn{gml\_uex\_peano4} & GML\_Univ & classical & audited\\
\cref{thm:tc-phi}: Smith's two-valued interpretation & \isn{gml\_phi\_no\_neg\_id}, \isn{gml\_phi\_peano4},
  \isn{gml\_phi\_consistent}; \isn{gml\_phi\_sound}, \isn{gml\_phi\_not\_der}
  & GML\_Sets & classical & audited\\
the transcriptions & \isn{gms\_sderF}, \isn{gms\_derF},
  \isn{gms\_sderF\_lax}, \isn{gms\_swk\_ren}, \isn{gms\_sd\_uip} &
  GML\_Smith & definition; classical & audited\\
\cref{thm:tc-smith}: Into the explicit transcription & \isn{gms\_gml\_smith}, \isn{gms\_gmu\_smith},
  \isn{gms\_gml\_vctx} & GML\_Smith & classical & audited\\
\cref{thm:tc-smitha}: Ours and the Church-style variant & \isn{gmsa\_gml\_iff}, \isn{gmsa\_gmu\_iff} &
  GML\_Smith & classical & audited\\
\cref{thm:tc-phi-smith}: The two-valued interpretation of the transcriptions & \isn{gms\_phi\_consistent\_lax},
  \isn{gms\_phi\_consistent\_strict}, \isn{gmsa\_phi\_consistent},
  \isn{gms\_phi\_no\_neg\_id\_lax}, \isn{gms\_phi\_no\_neg\_id\_strict},
  \isn{gmsa\_phi\_no\_neg\_id}, \isn{gms\_phi\_peano4\_lax},
  \isn{gms\_phi\_peano4\_strict}, \isn{gmsa\_phi\_peano4};
  \isn{gms\_phi\_not\_der\_lax}, \isn{gms\_phi\_not\_der\_strict},
  \isn{gmsa\_phi\_not\_der}; \isn{gms\_phi\_sound},
  \isn{gms\_gml\_N0\_lax}, \isn{gms\_phi\_gml\_N0} & GML\_Smith & classical &
  audited\\
the variant $\TTa$ & \isn{gmsa\_derF}, \isn{gmsa\_gu\_der},
  \isn{gmsa\_gl\_der}, \isn{gmsa\_er\_sder}, \isn{gmsa\_drop\_der},
  \isn{gmsa\_Jfree\_iff} & GML\_Smith & definition; classical & audited\\
the term model (\cref{sec:tcalc:tm}) & \isn{gtm\_st}, \isn{gtm\_nv},
  \isn{gtm\_gst}, \isn{gtm\_gnv}, \isn{gtm\_gstS}, \isn{gtm\_num};
  \isn{gtm\_EL}, \isn{gtm\_TyR}, \isn{gtm\_per}, \isn{gtm\_tgt},
  \isn{gtm\_L\_all}, \isn{gtm\_gnv\_iff} & GML\_TM & definition;
  classical & audited\\
\cref{thm:tc-tm-eval}: Evaluation in the term model & \isn{gtm\_eval}, \isn{gtm\_eval\_unique},
  \isn{gtm\_eval\_red}, \isn{gtm\_eval\_eq}, \isn{gtm\_num\_inj} &
  GML\_TM & classical & audited\\
\cref{thm:tc-tm-con}: Consistency by the term model & \isn{gtm\_no\_0eqS}, \isn{gtm\_no\_id01},
  \isn{gtm\_no\_Fin0} & GML\_TM & classical & audited\\
\cref{thm:tc-tm-smith}: The transcriptions in the term model & \isn{gtm\_strict\_sound}, \isn{gtm\_strict\_no\_0eqS},
  \isn{gtm\_strict\_no\_id01}, \isn{gtm\_strict\_eval\_unique},
  \isn{gtm\_strict\_eval\_eq}, \isn{gtm\_strict\_num\_inj},
  \isn{gtm\_church\_no\_0eqS}, \isn{gtm\_church\_eval} & GML\_TM &
  classical & audited\\
\multicolumn{5}{@{}l}{\emph{The reading at sets (\cref{sec:tsets})}}\\
the generic layer & \isn{gml\_jsig}, \isn{gml\_fsig},
  \isn{gml\_sound}, \isn{gml\_usound} & GML\_Sets, GML\_Univ &
  definition; classical & audited\\
the instance & \isn{gml\_nat\_gzf} & GML\_Sets & classical & mechanized\\
\cref{thm:ts-reduce}: The reduction to the set calculus & \isn{gml\_fin0\_ent}, \isn{gml\_01\_ent} &
  GML\_Sets & classical & audited\\
\cref{thm:ts-con,thm:ts-con-cm,thm:ts-con-rel}: Consistency under the fixed-point hypothesis, under the class hypothesis, and relative to \gminus\ &
  \isn{gml\_sets\_consistent}, \isn{gml\_sets\_consistent\_cm},
  \isn{gml\_sets\_rel\_consistent} & GML\_Sets & classical & audited; the last: mechanized\\
\cref{thm:ts-fin}: Consistency without the natural numbers & \isn{gml\_sets\_fin\_consistent},
  \isn{gml\_sets\_fin\_neq}, \isn{gml\_sets\_fin\_eq} & GML\_Sets &
  classical & audited; \isn{gml\_sets\_fin\_neq}: mechanized\\
\cref{thm:ts-univ}: Consistency with one universe, under a model hypothesis & \isn{gml\_u\_consistent},
  \isn{gml\_u\_fin\_consistent}, \isn{gml\_u\_fin0\_ent},
  \isn{gml\_Univ0}, \isn{gml\_psat\_unique},
  \isn{gzf\_evalA.gml\_uZ\_psat\_total} & GML\_Univ & classical & audited; the last: mechanized\\
the calculus with indexed universes (\cref{sec:tsets:tower}) &
  \isn{gmt\_derF}, \isn{gmt\_der}, \isn{gmt\_der\_fin}; the rules
  \isn{gmt\_d\_cU}, \isn{gmt\_d\_cUT}, \isn{gmt\_d\_cum},
  \isn{gmt\_d\_cumT}, \isn{gmt\_d\_cumEq} & GMT\_Sets & definition &
  audited\\
\cref{thm:ts-tower-emb}: The bound, and $\Mu$ as the calculus with one indexed universe & \isn{gmt\_derF\_mono},
  \isn{gmt\_derF\_inf\_iff}, \isn{gmt\_of\_gmu}, \isn{gmt\_one\_iff};
  \isn{gmt\_col\_der1}, \isn{gmt\_derF\_fin\_support},
  \isn{gmt\_sc\_sound} & GMT\_Sets & classical & audited\\
the reading with indexed universes & \isn{gmt\_fu}, \isn{gmt\_interp},
  \isn{gmt\_tup}, \isn{gmt\_prj}, \isn{gmt\_prj\_tup}, \isn{gmt\_otow},
  \isn{gmt\_otowF}, \isn{gmt\_gtg\_open} & GMT\_Sets & definition;
  classical & audited\\
\cref{thm:ts-tower-reduce}: The reduction to a level & \isn{gmt\_gtg\_reduce},
  \isn{gmt\_gtg\_reduce\_fin} & GMT\_Sets & classical & audited\\
\cref{thm:ts-tower-con}: Consistency under the level hypotheses & \isn{gmt\_consistent\_N},
  \isn{gmt\_consistent\_W}, \isn{gmt\_consistent\_A};
  \isn{gmt\_chainW}, \isn{gmt\_consistent\_all},
  \isn{gmt\_consistent\_fin\_N}, \isn{gmt\_u\_consistent} & GMT\_Sets &
  classical; definition & audited\\
\cref{thm:ts-tower-zero}: No universe, no natural numbers & \isn{gmt\_zero\_fin\_consistent} & GMT\_Sets
  & classical & audited\\
\cref{thm:ts-tower-self}: Self-membership of a universe code & \isn{gmt\_gtg\_self}, \isn{gmt\_no\_self\_N},
  \isn{gmt\_no\_self\_W}; \isn{gmt\_gtg\_self\_fin},
  \isn{gmt\_no\_self\_fin\_N}, \isn{gmt\_no\_self\_all},
  \isn{gmt\_no\_self\_mem} & GMT\_Sets & classical & audited\\
\multicolumn{5}{@{}l}{\emph{The reading at codes (\cref{sec:tcodes})}}\\
the machine & \isn{cmL}, \isn{cmVal}, \isn{cmInst}, \isn{cmLam} &
  RGA\_AppMach & definition & audited\\
closure conversion, relations & \isn{gmkC}, \isn{gmk\_per},
  \isn{gmk\_holds} & GML\_Codes & definition & audited\\
\cref{thm:tk-host}: The host locale's assumptions & \isn{gmk\_host} & GML\_Codes & definition & audited\\
\cref{thm:tk-guard,thm:tk-pos}: The trivial guard; positivity of source types & \isn{gml\_derGF}, \isn{gml\_derGF\_True},
  \isn{gml\_pos}, \isn{gml\_derP}, \isn{gml\_derP\_der}, \isn{gmk\_soundG} &
  GML\_Codes & definition; classical & audited\\
positivity meets the locale & \isn{gmk\_host\_pos} & GML\_Codes &
  classical & audited\\
\cref{thm:tk-soundP}: Soundness in \rga & \isn{gmk\_soundP}, \isn{gmk\_vctx} & GML\_Codes
  & classical; host & audited\\
\cref{thm:tk-total}: Closed readings and totality & \isn{gmk\_closed\_El}, \isn{gmk\_total\_N},
  \isn{gmk\_total\_fun} & GML\_Codes & classical; host & audited\\
\cref{thm:tk-codeval}: The numeral value of the compiled code & \isn{gmk\_codeval\_N}, \isn{gmk\_codeval\_N\_eq},
  \isn{gmk\_codeval\_fun} & GML\_Codes & classical & audited\\
\cref{thm:tk-totall}: A quantified totality sentence in \rga & \isn{gmk\_total\_fun\_all} & GML\_Codes &
  classical; host & audited\\
\cref{thm:tk-con}: Consistency of the sub-calculus & \isn{gmk\_consistent}, \isn{gmk\_smith} &
  GML\_Codes & classical & audited\\
\cref{thm:tk-nonpos} (No closed element of $(\NT \to \NT) \to \NT$ in $\Mpos$) and controls & \isn{gpg\_ctl\_no\_el\_nonpos},
  \isn{gpg\_ctl\_no\_el\_nonpos\_cod}, \isn{gpg\_ctl\_full\_el\_nonpos},
  \isn{gpg\_ctl\_vctx\_fun}, \isn{gpg\_ctl\_vctx\_functional\_not} &
  GML\_PG & classical & audited\\
\cref{thm:tk-gmahost,thm:tk-perB}: The second host locale; every relation instance is decided & \isn{gma\_host}, \isn{gma\_per\_B},
  \isn{gma\_host\_top} & GML\_Codes\_ATI & definition; classical & audited\\
\cref{thm:tk-soundT,thm:tk-totalT}: Soundness of the universe-free calculus; totality at $\NT$ & \isn{gma\_soundT},
  \isn{gma\_closed\_El}, \isn{gma\_total\_N}, \isn{gma\_total\_fun} &
  GML\_Codes\_ATI & classical; host & audited\\
\cref{thm:tk-om}: The omega assumption & \isn{gma\_omhost}, \isn{gma\_om}; at \oga
  \isn{omega\_sound0} & GML\_Codes\_ATI; OGA & definition; classical & audited\\
\cref{thm:tk-codevalT}: Unique numeral values & \isn{gma\_val\_unique}, \isn{gma\_codeval\_N},
  \isn{gma\_codeval\_N\_eq}, \isn{gma\_codeval\_fun} & GML\_Codes\_ATI &
  classical & audited\\
\cref{thm:tk-nowit}: \oga has no witness property & \isn{oga\_no\_witness\_property} & PG\_Extract &
  classical & mechanized\\
\cref{thm:tk-conT}: Consistency of the universe-free calculus & \isn{gma\_consistent} & GML\_Codes\_ATI & classical & audited\\
\cref{thm:tk-codeval-rga}: Unique numeral values of the compiled code, derived in \rga & \isn{gpg\_codeval\_N\_rga},
  \isn{gpg\_codeval\_fun\_rga}, \isn{gpg\_codeval\_N\_oga},
  \isn{gpg\_codeval\_fun\_oga} & GML\_PG & classical & audited\\
\cref{thm:tk-ex}: Examples & \isn{gma\_ex\_app\_one}, \isn{gma\_ex\_app\_val},
  \isn{gpg\_ctl\_T\_codeval}, \isn{gpg\_ctl\_T\_val},
  \isn{gpg\_ctl\_refute\_PiF}, \isn{gpg\_ctl\_T\_wrong},
  \isn{gpg\_ctl\_open\_read} & GML\_Codes\_ATI, GML\_PG & classical & audited\\
no universe at codes & \isn{up\_itb\_not\_omega\_sound} & IGA\_Univ &
  classical & mechanized\\
\multicolumn{5}{@{}l}{\emph{The strict rule-implication and the host \rgaRI\ (\cref{sec:rimp})}}\\
\cref{def:sri-tab,thm:sri-tab}: Tables; the table predicate at the numeral order & \isn{sri\_tab}, \isn{sri\_host.sri\_sv}; \isn{sri\_host.sri\_ante\_gd}, \isn{rga.sri\_tab\_numI} &
  RGA\_SRI (RK\_Tab, RK\_Eval; RK\_Eval, RK\_Tab) & definition; classical & audited; the last: mechanized\\
\cref{def:sri-ord,thm:sri-ord}: Order packages; the numeral order is a valued package, with the lexicographic order of levels & \isn{sri\_ord}, \isn{sri\_ordv}; \isn{rga.sri\_ordv\_num}, \isn{rga.sri\_lex\_num} &
  RGA\_SRI (RK\_Ord; RK\_Ord, RK\_Eval) & definition; classical & mechanized\\
the guard discipline (\cref{defi:app-rimp:gd}) & \isn{rga.sri\_gd} &
  RGA\_SRI (RK\_Gd) & definition & audited\\
\cref{thm:sri-tab-lv}: Tables without self-mention & \isn{sri\_tab\_lv}; \isn{rga.sri\_tab\_scanI}, \isn{rga.sri\_tab\_lvI} &
  RGA\_SRI (RK\_Tab) & definition; classical & audited\\
\cref{thm:sri-rules}: The two rules & \isn{sri\_host0.sri\_ir\_I}, \isn{sri\_host.sri\_ir\_E} &
  RGA\_SRI (RK\_Host) & classical; host & audited\\
the host & \isn{sri\_host}, \isn{sri\_host0} &
  RGA\_SRI (RK\_Host) & definition & audited\\
\cref{thm:sri-empty}: The empty table is \rga & \isn{rga.sri\_empty\_eq} &
  RGA\_SRI (RK\_Bridge) & classical & audited\\
the tables of the checks & \isn{rga.sri\_host\_empty}, \isn{rga.sri\_host\_tiny}; \isn{rga.sri\_host\_two} &
  RGA\_SRI (RK\_Check; RK\_Check3) & classical & audited; the last: mechanized\\
\cref{thm:sri-clause}: The clause and the level table & \isn{sri\_host.sri\_clause\_I}, \isn{sri\_host.sri\_clause\_E}; \isn{sri\_host.sri\_L}, \isn{sri\_host.sri\_lev}, \isn{sri\_host.sri\_lev\_num}, \isn{sri\_host.sri\_T\_unf} &
  RGA\_SRI (RK\_Clause; RK\_Eval) & classical; definition; classical & audited; \isn{sri\_lev\_num}: mechanized\\
\cref{thm:sri-Ltop}: The level table is truth at the top & \isn{sri\_hostv.sri\_L\_iff\_top} &
  RGA\_SRI (RK\_Level) & classical & audited\\
\cref{thm:sri-compat}: Without self-mention the levels are the ranks & \isn{sri\_host.sri\_LO}; \isn{sri\_host\_lv.sri\_LO\_agree}, \isn{sri\_host\_lv.sri\_LO\_top} &
  RGA\_SRI (RK\_Compat) & definition; classical & audited\\
\cref{thm:sri-sound}: Soundness & \isn{sri\_sound}, \isn{sri\_sound.sri\_prf\_sound}, \isn{rga.sri\_sound\_noX} &
  RGA\_SRI (RK\_Sound) & definition; classical & audited\\
\cref{thm:sri-true}: Derivability is truth & \isn{sri\_sound.sri\_true\_iff}; \isn{sri\_host0.sri\_complete\_open} &
  RGA\_SRI (RK\_Sound; RK\_Compl) & classical & audited\\
\cref{thm:sri-cons}: Consequences of soundness & \isn{sri\_sound.sri\_consistent}, \isn{sri\_sound.sri\_no\_contra}, \isn{sri\_sound.sri\_disj\_prop}, \isn{sri\_sound.sri\_not\_all\_witness} &
  RGA\_SRI (RK\_Sound) & classical & audited\\
\cref{thm:sri-ri}: Internalized entailment & \isn{sri\_sound.sri\_ri\_iff}; \isn{sri\_sound.sri\_ri\_not\_refuted} &
  RGA\_SRI (RK\_Sound; RK\_Check3) & classical & audited; the last: mechanized\\
\cref{thm:sri-pg}: The host meets the certificate interface & \isn{rga\_syntax.sri\_cert\_iface}, \isn{sri\_sound.sri\_pg} &
  RGA\_SRI (RK\_Bridge) & definition; classical & audited\\
the restriction to \rga's language (\cref{sec:rimp:eval}) & \isn{sri\_sound.sri\_base\_gsem\_sound} &
  RGA\_SRI (RK\_Bridge) & classical & audited\\
\cref{def:sri-pgh,thm:sri-pgh}: The predicate of a proof-grounded host; at tables computable on codes, the host is proof-grounded & \isn{sgm\_pg}; \isn{sri\_tab\_rev.sgm\_noX\_pg},
  \isn{rga.grk\_pg}; \isn{sri\_sound.sri\_base\_omega\_true} &
  SIGA\_Meta (SGM\_PG); SIGA\_Meta\_Host0 (SGM\_Host0); RGA\_SRI
  (RK\_CertOnly) & definition; classical & audited; the definition and the
  last: mechanized\\
the remarks after \cref{thm:sri-pgh} & \isn{sgm\_pg\_iff};
  \isn{sri\_tab\_rev.sgm\_noX\_re};
  \isn{sri\_sound.sri\_cert\_only}, \isn{sri\_sound.sri\_cert\_full},
  \isn{sri\_sound.sri\_true\_iff\_full};
  \isn{sri\_host0.sri\_not\_gsem\_sound} & SIGA\_Meta (SGM\_PG);
  SIGA\_Meta\_Host0 (SGM\_Host0); RGA\_SRI (RK\_CertOnly, RK\_CertFull) &
  classical & mechanized; \isn{sgm\_noX\_re}: audited\\
\rga\ and \iga\ are proof-grounded (\cref{sec:base:cat}) &
  \isn{rga.sgm\_rga\_proof\_grounded}
  (from the rule-by-rule soundness \isn{rga\_gsem\_sound}, restated as
  \isn{pg\_rga\_gsem\_sound}, by \isn{sgm\_pg0\_iff}),
  \isn{rga.sgm\_iga\_proof\_grounded};
  \isn{rga.rga\_open\_iff} (the RGA paper's certificate-only form of
  the equivalence), \isn{rga.gi\_gwosr\_open\_iff} & SIGA\_Meta
  (SGM\_PG); RGA (RGA\_\allowbreak GSem\_\allowbreak Conseq, RGA\_Sound); IGA\_PGSem (GSem\_IGA) & classical &
  mechanized\\
\cref{thm:sri-bad}: Without a table condition, $0 = 1$ & \isn{rga.sri\_bad\_bot}, \isn{rga.sri\_bad\_not\_gd}, \isn{rga.sri\_bad\_not\_tab} &
  RGA\_SRI (RK\_Check3) & classical & audited\\
\cref{thm:sri-curry}: The fixed point is no number & \isn{sri\_host.sri\_cfix\_no\_value}, \isn{sri\_sound.sri\_cfix\_not\_N} &
  RGA\_SRI (RK\_Check2) & classical & audited\\
\cref{thm:tk-rimhost} (The former-parametric interface); the generic readings & \isn{rim\_host};
  \isn{rim\_host\_top}, \isn{rim\_host.rim\_soundG},
  \isn{rim\_host\_top.rim\_soundT} & GML\_Codes (GMK\_Imp; GMK\_Inst) &
  definition; classical & audited\\
\cref{thm:grk-tabdef}: The type-layer table & \isn{grk\_imp}, \isn{grk\_E}, \isn{grk\_ar}, \isn{grk\_lv}, \isn{grk\_ante} &
  GML\_SRI (GRK\_Tab) & definition & audited\\
\cref{thm:grk-tab}: A table without self-mention, and a sound host & \isn{rga.grk\_tab\_lv}; \isn{rga.grk\_tab}, \isn{rga.grk\_sound}, \isn{rga.grk\_consistent} &
  GML\_SRI (GRK\_Tab) & classical & audited\\
\cref{thm:grk-read}: The third instance & \isn{rga.grk\_rim\_host\_top}, \isn{rga.grk\_soundT}; \isn{rga.grk\_soundT\_El} &
  GML\_SRI (GRK\_Inst; GRK\_Val) & classical; host & audited\\
\cref{thm:grk-codeval}: Numeral values in the host & \isn{rga.grk\_total\_N}, \isn{rga.grk\_codeval\_N}, \isn{rga.grk\_codeval\_fun} &
  GML\_SRI (GRK\_Val) & classical (the first: host) & audited\\
invariance of the value (\cref{sec:rimp:val}) & \isn{rga.grk\_codeval\_N\_eq}, \isn{rga.grk\_codeval\_N\_eq\_rga} &
  GML\_SRI (GRK\_Val) & classical & audited\\
the numeral's code (\cref{sec:rimp:val}) & \isn{rga.gmd\_num\_code} &
  GML\_SRI\_Diag (GMD\_Code) & classical; \rga & mechanized\\
\cref{thm:grk-codeval-rga}: Unique numeral values of the compiled code, derived in \rga: a second proof & \isn{rga.grk\_codeval\_N\_rga}, \isn{rga.grk\_codeval\_fun\_rga} &
  GML\_SRI (GRK\_Val, GRK\_Same) & classical & audited\\
\cref{thm:grk-total}: A quantified totality sentence in the host & \isn{rga.grk\_total\_fun\_all}, \isn{rga.grk\_total\_fun\_all\_wft} &
  GML\_SRI (GRK\_Tot) & classical (the first: host) & audited\\
the diagonal term (\cref{sec:rimp:price}) & \isn{gmdD},
  \isn{gmd\_D\_der}, \isn{rga.gmd\_D\_eq}; \isn{rga.gmd\_D\_tm},
  \isn{rga.gmd\_D\_red} & GML\_SRI\_Diag (GMD\_Term, GMD\_Val; GMD\_TM) &
  definition; classical & audited\\
the guard at the diagonal term's type (\cref{sec:rimp:price}) &
  \isn{gmk\_ex\_neg\_guard} & GML\_Codes (GMK\_Ex) & classical &
  mechanized\\
\cref{thm:gmd-nottot}: \rga\ does not derive the totality sentence of the compiled code of the diagonal term & \isn{rga.gmd\_not\_tot}, \isn{rga.gmd\_inst},
  \isn{rga.gmd\_true}, \isn{rga.gmd\_host\_tot},
  \isn{rga.gmd\_not\_conservative}; \isn{rga.gmd\_tot\_closed} &
  GML\_SRI\_Diag (GMD\_NotTot, GMD\_Facts) & classical (\isn{gmd\_inst}:
  \rga; \isn{gmd\_host\_tot}: host) & audited\\
\cref{thm:gmd-codeval}: The machine value at numerals & \isn{rga.gmd\_codeval\_any},
  \isn{rga.gmd\_codeval\_eq\_any}, \isn{rga.gmd\_codeval} &
  GML\_SRI\_Diag (GMD\_Code) & classical; \rga & audited\\
\cref{thm:gmd-any}: Every presentation in $\Mc$ & \isn{rga.gmd\_not\_tot\_any},
  \isn{rga.gmd\_not\_all\_fun}, \isn{rga.gmd\_not\_pos\_any},
  \isn{rga.gmd\_not\_pos} & GML\_SRI\_Diag (GMD\_NotTot) & classical &
  audited\\
\cref{thm:grk-con}: Consistency of the universe-free calculus, a second proof & \isn{rga.grk\_consistent\_calc} &
  GML\_SRI (GRK\_Val, GRK\_Same) & classical & audited\\
\cref{thm:grk-ex}: An example & \isn{rga.grk\_ex\_app\_zero} &
  GML\_SRI (GRK\_Ex) & classical & audited\\
\cref{thm:grk-curry}: The fixed point at the product former & \isn{rga.grk\_curry\_no\_value}, \isn{rga.grk\_curry\_not\_N}, \isn{rga.grk\_curry\_former\_not\_derivable}; \isn{rga.grk\_curryN\_former\_not\_derivable}, \isn{rga.grk\_curry\_hyp\_bot} &
  GML\_SRI (GRK\_Curry) & classical & audited; the last two: mechanized\\
\cref{thm:sri-halt}: Enumerability, recursiveness and the halting family & \isn{renp}, \isn{recs}, \isn{diagK}; \isn{rga.ofam}, \isn{rga.ouniv} &
  GD (Step\_\allowbreak Enumerable, Step\_\allowbreak Recursion, BGA\_RE\_\allowbreak Semantics); RGA (RGA\_Omega) & definition & trunk definitions\\
\cref{thm:sri-tabre}: Tables computable on codes & \isn{sri\_tab\_re} &
  GML\_SRI\_RE (RKR\_Kit) & definition & audited\\
\cref{thm:sri-re}: Enumerability & \isn{sri\_tab\_re.n2pr\_rkr\_der}, \isn{sri\_tab\_re.rkr\_entails\_re} &
  GML\_SRI\_RE (RKR\_RE) & classical & audited\\
\cref{thm:sri-gap}: A gap at the halting family & \isn{sri\_tab\_rev.rkr\_halting\_undecided}, \isn{sri\_tab\_rev.rkr\_no\_biv}, \isn{sri\_tab\_rev.rkr\_ati\_not\_admissible} &
  GML\_SRI\_RE (RKR\_RE) & classical & audited\\
\cref{thm:sri-univ}: The universal table & \isn{rga.rku\_tab\_lv}; \isn{rga.rku\_tab}; \isn{rga.rku\_tab\_re} &
  GML\_SRI\_RE (RKU\_Tab; RKU\_PR) & classical & audited\\
\cref{thm:sri-noati}: One index for every table without self-mention & \isn{rga.sri\_halting\_undecided\_uniform}, \isn{rga.sri\_no\_ati\_uniform}, \isn{rga.sri\_ati\_not\_admissible} &
  GML\_SRI\_RE (RKU\_Main) & classical & audited\\
\cref{thm:grk-noati}: At the type-layer table: an underived bivalence instance, and totality induction is not admissible & \isn{rga.grk\_no\_ati}, \isn{rga.grk\_ati\_not\_admissible} &
  GML\_SRI\_RE (RKU\_Main) & classical & audited\\
\cref{thm:grk-re}: The type-layer table is computable on codes & \isn{rga.grk\_tab\_re}, \isn{rga.n2pr\_grk\_der}, \isn{rga.grk\_entails\_re}, \isn{rga.grk\_re\_not\_recs} &
  GML\_SRI\_RE (RKG\_Tab) & classical & audited\\
\cref{thm:sri-undec}: Derivability is not recursive & \isn{sri\_sound.rkr\_diagK\_iff}, \isn{sri\_sound.rkr\_not\_recs}, \isn{rga.sri\_noX\_not\_recs}, \isn{rga.grk\_not\_recs} &
  GML\_SRI\_RE (RKR\_Undec) & classical & audited\\
\cref{thm:rga-rosser}: Non-recursiveness for sets containing \rga's theorems and no contradictory pair & \isn{ros\_insep}, \isn{rga.rsx\_T\_A}, \isn{rga.rsx\_T\_B},
  \isn{rga.rga\_rosser\_nonrec}, \isn{rga.rga\_rosser\_nonrec\_ent},
  \isn{rga.rga\_thm\_nonrec}; \isn{rga.rga\_rosser\_nonrec\_ent\_closed} &
  RGA (RGA\_\allowbreak Rosser\_\allowbreak Sep) & classical (the two derivations: host \rga) & audited; the last: mechanized\\
\cref{thm:sri-rosser}: The schema at the hosts & \isn{sri\_sound.rkr\_rosser\_not\_recs},
  \isn{rga.sri\_noX\_rosser\_not\_recs}, \isn{rga.rku\_rosser\_not\_recs},
  \isn{rga.grk\_rosser\_not\_recs} &
  GML\_SRI\_RE (RKR\_Rosser) & classical & mechanized\\
\cref{thm:grk-sep}: What \oga\ and \ati\ derive and $\rgaRIM$ does not & \isn{oga.grk\_vs\_oga}, \isn{gcalc\_ati.grk\_vs\_ati} &
  GML\_SRI\_RE (RKU\_Main) & classical & audited\\
\cref{thm:grk-univread}: The reading at the universal table & \isn{rga.rku\_soundT} &
  GML\_SRI\_RE (RKU\_Read) & classical; host & audited\\
the universal host's interface (\cref{sec:rimp:comp}) & \isn{rga.rku\_read\_rim\_host\_top} &
  GML\_SRI\_RE (RKU\_Read) & classical & audited\\
\multicolumn{5}{@{}l}{\emph{The frontier (\cref{sec:pgfront})}}\\
\cref{thm:pf-pib}: The interface at the hereditarily finite sets & \isn{gpg\_pib\_hf} & GML\_PG & classical & audited\\
\cref{thm:pf-fin}: Reading $\Mfin$ in every calculus with \rga's rules & \isn{gpg\_fin\_interp\_hf}, \isn{gpg\_fin\_El\_hf},
  \isn{gpg\_fin\_ElEq\_hf}, \isn{gpg\_fin\_neq\_hf},
  \isn{gpg\_fin\_neq\_rga}, \isn{gpg\_ex\_A2\_read} & GML\_PG &
  classical; host & audited\\
\cref{thm:pf-adopt,cor:pf-adopt}: The adoption systems satisfy the rule-by-rule form of soundness; proof-groundedness, disjunction, witnesses, no fiction & \isn{pgf\_adr\_gsem\_sound},
  \isn{pgf\_adi\_gsem\_sound}, \isn{pgf\_adr\_disj\_prop},
  \isn{pgf\_adr\_not\_all\_witness}, \isn{pgf\_adr\_no\_fict},
  \isn{pgf\_adi\_disj\_prop}, \isn{pgf\_adi\_not\_all\_witness},
  \isn{pgf\_adi\_no\_fict} & PG\_Frontier & classical & audited\\
exactness of the adoption systems (after \cref{thm:pf-adopt}) &
  \isn{pgf\_adr\_open\_iff}, \isn{pgf\_adi\_open\_iff} & PG\_Frontier
  (PGF\_Adopt, PGF\_AdoptI) & classical & mechanized\\
proof-groundedness of the adoption systems (\cref{cor:pf-adopt} and the text before it) &
  \isn{pgf\_n2pr\_adr\_derives}, \isn{pgf\_n2pr\_adi\_derives},
  \isn{pgf\_adr\_entails\_re}, \isn{pgf\_adi\_entails\_re},
  \isn{pgf\_adr\_pg\_re}, \isn{pgf\_adi\_pg\_re},
  \isn{pgf\_adr\_pg0\_parts}, \isn{pgf\_adi\_pg0\_parts},
  \isn{pgf\_adr\_halting\_undecided}, \isn{pgf\_adi\_halting\_undecided} &
  PG\_Frontier (PGF\_CmpRec, PGF\_RE, PGF\_Enum, PGF\_EnumPG) &
  classical & audited\\
\cref{thm:pf-adopt-sep}: Adoption and consistency sentences & \isn{adr\_separation}, \isn{adi\_ConIGA},
  \isn{adi\_ConRGA}, \isn{adi\_separation\_RGA},
  \isn{gi\_goedel2\_ConIGA} & RGA\_Adopt, IGA\_Adopt, IGA\_Goedel &
  classical & mechanized\\
\cref{thm:pf-hc}: A membership that is not derived decided, between two elements of the core & \isn{pgf2\_in\_HC}, \isn{pgf2\_mem\_B\_iff},
  \isn{pgf2\_hcMem\_undecided}, \isn{pgf2\_rga\_hcMem\_undecided},
  \isn{pgf2\_iga\_hcMem\_undecided}; the first family
  \isn{pgf\_mem\_B\_iff} & PG\_Frontier & classical & mechanized (the
  first family: audited)\\
the never-halts universal undecided in \iga\ (\cref{thm:pf-hc}; \cref{sec:rimp:comp}) & \isn{gi\_halting\_undecided} &
  IGA\_RE (RE\_IGA) & classical & mechanized\\
\cref{thm:pf-curry}: Curry: a former with unrestricted introduction derives $0 = 1$ & \isn{gpg\_rimp\_core}, \isn{gpg\_rimp},
  \isn{gpg\_curry}, \isn{gpg\_rimp\_core\_imp}, \isn{gpg\_rimp\_not\_rga}
  & GML\_PG & definition; classical & audited\\
\cref{thm:gzf-ati}: Arithmetic totality is a derived rule of the set calculus & \isn{hat\_gzf\_ati},
  \isn{hat\_gtg\_ati}; the locale facts \isn{hat\_ati}
  (locale \isn{hat\_ord}), \isn{hat\_full\_ati} (locale \isn{hat\_full}); \isn{hat\_on\_inj}, \isn{hat\_surj\_N},
  \isn{hat\_psi\_B} & Hybrids\_ATI (HAT\_Kit) & classical & audited\\
\cref{thm:one-oga}: The set calculus with infinity, number induction and foundation contains \oga's derivations & \isn{hat\_gzf\_oga},
  \isn{hat\_gtg\_oga}, \isn{hat\_gtgA\_oga}; the generic forms
  \isn{oga.hat\_oga\_valid\_into}, \isn{oga.hat\_oga\_into} & Hybrids\_ATI (HAT\_OGA) & classical & audited\\
\cref{thm:one-not-pg}: No certificate evaluation makes every theorem true & \isn{hat\_gtgA\_not\_cert\_sound},
  \isn{hat\_gtgA\_cert\_unsound},
  \isn{hat\_gtg\_not\_cert\_sound},
  \isn{hat\_gtg\_cert\_unsound},
  \isn{hat\_gzf\_not\_cert\_sound},
  \isn{hat\_gzf\_cert\_unsound}; the generic forms
  \isn{hat\_cert\_gen}, \isn{hat\_not\_cert\_sound\_gen};
  \isn{cert\_sem\_gap} & Hybrids\_ATI (HAT\_Cert); IGA\_PGSem & classical &
  audited\\
\cref{thm:oga-not-pg}: No certificate evaluation makes every theorem of \oga\ true & \isn{oga.hat\_oga\_not\_cert\_sound},
  \isn{oga.hat\_oga\_cert\_unsound},
  \isn{oga.hat\_oga\_cert\_unsound\_witness}; the generic forms
  \isn{hat\_cert\_gen}, \isn{hat\_not\_cert\_sound\_gen},
  \isn{hat\_cert\_gen\_witness}; \isn{cert\_sem\_gap};
  \isn{oga.oga\_entails\_re}, \isn{oga.entails\_embed},
  \isn{oga.ofam\_decided}; the rule-by-rule form
  \isn{ex\_oga\_not\_gsem\_sound} (\cref{sec:base:cat}) & Hybrids\_ATI (HAT\_OGA, HAT\_Cert); IGA\_PGSem; OGA; PG\_Extract &
  classical & audited\\
\cref{rem:gzf-ati-sep}: The rule is not admissible inside $\{\PNind, \PFound\}$ & \isn{hat\_nf\_not\_dec},
  \isn{hat\_nf\_ati\_not\_admissible},
  \isn{hat\_ati\_inf\_sep}, \isn{hat\_hft\_id};
  \isn{rga\_ouniv\_not\_decided} & Hybrids\_ATI (HAT\_Dec);
  RGA\_Paper\_Facts & classical & audited\\
set-level totality (argued) & \isn{gzf\_pure\_fm\_decided},
  \isn{gzf\_ent\_re}, \isn{ati\_cert\_unsound} & GZF, GZF\_RE,
  IGA\_PGSem & classical (the steps) & mechanized (the steps)\\
\cref{thm:pf-inf}: A separated subset of $\NT$ with a decided equation & \isn{gpg\_sep\_eq\_dec}, \isn{gpg\_sepN\_eq\_dec},
  \isn{gpg\_inf\_ne0\_neq}, \isn{gpg\_inf\_refl\_eq},
  \isn{gpg\_inf\_ne0\_neq\_gzf\_inf}, \isn{gpg\_inf\_refl\_eq\_gzf\_inf}
  & GML\_PG & classical & audited\\
\bottomrule
\end{longtable}
\endgroup

\subsection{Statements as generated}
\label{sec:app-stmts}
This subsection is the fidelity record of the main text.  For each
theorem-like environment of the main text, in the order of the
sections, it gives the Isabelle statements under the environment's
names, as generated from the development (the session
\isn{Hybrids\_Paper\_Statements}), that are not printed at the
environment itself; the statements that the running text of a section
names are listed first.  A statement that a proof appendix or
Appendix~\ref{sec:app-hyp} prints is named with its place, and the
others are printed here.  The paragraphs ``Reading the statements''
read identifiers and say which statements are in locale form; the
displays are read as \cref{sec:base:gcalc} says.  All of it can be
skipped.

\paragraph{\Cref{sec:gzf}.}

\medskip\noindent\textbf{The named systems (\cref{sec:gzf}).}
\isastmt{gzf-base-def}
\isastmt{gzf-full-def}
\isastmt{gzf-minus-def}

\medskip\noindent\textbf{\cref{thm:gzf-pure} (Pure formulas are decided under set-level totality).}
\isastmt{gzf-pure-fm-decided}

\medskip\noindent\textbf{\cref{thm:gzf-re} (Derivability is by proof lists and is enumerable).}
Printed with the proof or the definitions: \isn{gzf\_ent\_iff\_entails}, \isn{gzf\_ent\_re} in Appendix~\ref{sec:app-sets:re}.

\paragraph{\Cref{sec:transl}.}

\medskip\noindent\textbf{\cref{thm:transl-embed} (Well-formed proofs of \zfc\ translate into the set calculus).}
Printed with the proof or the definitions: \isn{gzf\_zf\_embed} in Appendix~\ref{sec:app-sets:transl}.

\medskip\noindent\textbf{\cref{cor:transl-con} (A contradiction of the source gives one of the set calculus).}
Printed with the proof or the definitions: \isn{gzf\_zf\_consistency\_transfer} in Appendix~\ref{sec:app-sets:transl}.
\isastmt{gzf-base-zf-consistency-transfer}

\medskip\noindent\textbf{\cref{thm:transl-fin} (A contradiction of the source without infinity gives one of the set calculus).}
\isastmt{gzf-zf-consistency-transfer-fin}

\medskip\noindent\textbf{\cref{thm:transl-dec} (Translation without set-level totality, at a class of decided formulas).}
\emph{Reading the statements.}  The statement is stated in the locale \isn{gzfW\_D} and holds under its assumptions,
the bundle and the decidedness of the class; it is printed in locale
form, with the locale's predicate as the first hypothesis.
\isastmtLoc{gz-zf-embed-dec+1}

\medskip\noindent\textbf{\cref{thm:transl-hf} (\zf\ without infinity in \oga, at the hereditarily finite sets).}
\isastmt{gz-zf-embed-hf-oga}

\medskip\noindent\textbf{\cref{thm:transl-hilbert} (The Hilbert calculus).}
\isastmt{gxh-simulation}
\isastmt{gxh-contra-simulation}
\isastmt{gxh-zf-consistency}

\paragraph{\Cref{sec:price}.}

\medskip\noindent\textbf{The hypotheses (\cref{sec:price:hyp}).}
Printed with the proof or the definitions: \isn{full\_zf\_model\_def}, \isn{gz\_fpmodel\_def}, \isn{gzcm\_model2\_def} in Appendix~\ref{sec:app-hyp}.

\medskip\noindent\textbf{\cref{thm:price-ladder} (The ladder of hypotheses).}
Printed with the proof or the definitions: \isn{gz\_wmodel\_of}, \isn{gzcm\_inst1}, \isn{gzcm\_tier2}, \isn{gzcm\_fpmodel} in Appendix~\ref{sec:app-sets:ladder}.
\emph{Reading the statements.}  \isn{gzcm\_tier2} and \isn{gzcm\_fpmodel} are stated in the locales \isn{gzcm\_model1}
and \isn{gzcm\_model2} of the tier~1 and tier~2 hypotheses; they are
printed in locale form, with the locale's predicate as the hypothesis.

\medskip\noindent\textbf{\cref{thm:price-sound} (No contradiction under the model hypotheses).}
Printed with the proof or the definitions: \isn{gzf\_sound\_A} in Appendix~\ref{sec:app-sets:soundness}; \isn{gzcm\_sound2} in Appendix~\ref{sec:app-sets:ladder}.
\emph{Reading the statements.}  \isn{gzf\_sound\_A} and \isn{gzcm\_sound2} are stated in the locales \isn{gz\_fpmodel}
and \isn{gzcm\_model2} of the abstract fixed-point and the tier~2
hypotheses; they are printed in locale form, with the locale's
predicate as the hypothesis.

\medskip\noindent\textbf{\cref{thm:price-arith} (Truth of the derived sentences of arithmetic, under the full model hypothesis).}
\isastmt{gzf-arith-true}

\medskip\noindent\textbf{\cref{thm:price-hf} (Ackermann's coding is a model without infinity).}
Printed with the proof or the definitions: \isn{hf\_model\_core}, \isn{hf\_no\_inf} in Appendix~\ref{sec:app-sets:hf}.
\isastmt{hf-not-wmodel}

\medskip\noindent\textbf{\cref{thm:price-fin} (No contradiction without infinity).}
Printed with the proof or the definitions: \isn{zf\_fin\_wf\_consistent} in Appendix~\ref{sec:app-sets:hf}.

\paragraph{\Cref{sec:adopt}.}

\medskip\noindent\textbf{The general truth reading (\cref{sec:adopt:exact}).}
Printed with the proof or the definitions: \isn{cz\_ConOf\_true\_iffG} in Appendix~\ref{sec:app-sets:exact}.

\medskip\noindent\textbf{\cref{thm:adopt-tarski} (The satisfaction term agrees with the translation).}
Printed with the proof or the definitions: \isn{sat\_tarski} in Appendix~\ref{sec:app-sets:tarski}.

\medskip\noindent\textbf{\cref{thm:adopt-tot} (Satisfaction is decided).}
Printed with the proof or the definitions: \isn{sat\_TOT} in Appendix~\ref{sec:app-sets:tot}.
\emph{Reading the statements.}  The statement is printed in the
form of the locale \isn{sat\_gzf\_tot}, whose assumptions are $\PSati
\in \mathit{gp}$ and $\PNind \in \mathit{gp}$.

\medskip\noindent\textbf{\cref{thm:adopt-clauses} (The compositional clauses of satisfaction).}
Printed with the proof or the definitions: \isn{zsx\_ax\_All\_at}, \isn{satx\_axAll\_def} in Appendix~\ref{sec:app-sets:clauses}.
\emph{Reading the statements.}  The statements
are stated in the locale \isn{sat\_gzf\_tot}, whose assumptions are the
two tags, and are printed in locale form; the closed forms
\isn{zsx\_ax\_In}, \ldots, \isn{zsx\_ax\_Tarski} have the two tags as
premises.  Three of the sentences, the connective \isn{satx\_iff}, and the conjunction are
printed, with \isn{Qf} the quantifier over environments (at the set
calculus, the set quantifier), \isn{Ep} the update and \isn{prj} the
projection.
\isastmtLoc{zsx-ax-In-at+1}
\isastmtLoc{zsx-ax-Eq-at+1}
\isastmtLoc{zsx-ax-Neg-at+1}
\isastmtLoc{zsx-ax-Or-at+1}
\isastmtLoc{zsx-ax-Tarski-at+1}
\isastmt{satx-iff-def}
\isastmt{satx-axIn-def}
\isastmt{satx-axNeg-def}
\isastmt{satx-axTarski-def}

\medskip\noindent\textbf{\cref{thm:adopt-con} (The set calculus derives the consistency sentence of the \zfc\ checker).}
\isastmt{cz-tblZFCS-ConE-full}

\medskip\noindent\textbf{\cref{thm:adopt-con-fin} (The consistency sentence of the checker without the infinity row).}
\isastmt{cz-tblFinCS-ConE-at}

\medskip\noindent\textbf{\cref{thm:adopt-exact} (The checker and its consistency sentence are exact).}
Printed with the proof or the definitions: \isn{cz\_chkS\_complete}, \isn{cz\_tblS\_accept\_iff} in Appendix~\ref{sec:app-sets:exact}.

\medskip\noindent\textbf{\cref{cor:adopt-internal} (A second route from a contradiction of the source).}
\isastmt{cz-zf-transfer-internalS}

\medskip\noindent\textbf{\cref{thm:adopt-truth} (A contradiction of SC$^+$ or TU gives one of the set calculus).}
\isastmt{tc-SC-consistency-transfer}
\isastmt{tu-truth-consistency-transfer}

\paragraph{\Cref{sec:univ}.}

\medskip\noindent\textbf{The \zfc\ family of axioms (\cref{sec:univ}).}
\isastmt{gtg-zfcax-def}

\medskip\noindent\textbf{The sentences $\mathsf{RM}_k(\mathit{ax})$ (before \cref{thm:univ-top}).}
\emph{Reading the statements.}  In the generated
definition the source existential appears unfolded, as the negation of
the source quantifier \isn{trmAll}~$11$ applied to a negation.
\isastmt{gtg-cRM-def}

\medskip\noindent\textbf{The level hypotheses (\cref{sec:univ:sem}).}
\emph{Reading the statements.}  \isn{gtg\_chain\_1\_iff} is a fact of the locale
\isn{gzf\_evalA} of an abstract evaluation, printed in locale form.
\isastmt{gtg-chain-def}
\isastmtLoc{gtg-chain-1-iff+1}

\medskip\noindent\textbf{The extended table (before \cref{thm:univ-con}).}
Printed with the proof or the definitions: \isn{gtgc\_tbl\_def} in Appendix~\ref{sec:app-univ:con}.

\medskip\noindent\textbf{\cref{def:univ-levels} (The levels).}
\emph{Reading the statements.}  \isn{TwN}~$n$ is level $n$, \isn{TwA}
is level $\lvA$, and \isn{gset\_ops.gtg\_T}~\ldots~$k$ and
\isn{gset\_ops.gtg\_A}~\ldots, the sentences at the set calculus's
equality, membership and quantifier, are $\Ch{k+1}$ and $\UA$.
\isastmt{gtg-ax}
\isastmt{gtg-ent-iff}

\medskip\noindent\textbf{\cref{thm:univ-wrap} (Level~$0$ is the set calculus, and the levels are monotone).}
Printed with the proof or the definitions: \isn{gtg\_zero\_eq}, \isn{gtg\_of\_gzf}, \isn{gtg\_mono} in Appendix~\ref{sec:app-univ:levels}.

\medskip\noindent\textbf{\cref{thm:univ-dec} (Relativized formulas are decided).}
Printed with the proof or the definitions: \isn{gtg\_rz\_dec} in Appendix~\ref{sec:app-univ:inside}.
\emph{Reading the statements.}  The statement is printed in locale
form, with the predicate of the locale \isn{gml\_pib} as the first hypothesis.  In the
display, \isn{ent} is the calculus's entailment, $W$ the
well-formedness predicate of its signature and \isn{sS} sethood;
\isn{zf\_syntax.zz\_zwf}~\ldots~$\varphi$ says that $\varphi$ is a
well-formed source formula, \isn{gz\_tr} is the translation $\trz$, and
$t\;\mathbf{B}$ is $\dec{t}$.

\medskip\noindent\textbf{\cref{thm:univ-zfc} (A universe satisfies the axioms of \zfc, relativized to it).}
Printed with the proof or the definitions: \isn{gtg\_univ\_zfc}, \isn{gtg\_rel\_rep}, \isn{gtg\_rel\_ac} in Appendix~\ref{sec:app-univ:inside}.
\emph{Reading the statements.}  The statements are printed in locale form.  In the
displays, \isn{gzms}~$[U]$ is the substitution of $U$ for $v_0$,
\isn{gtg\_R}~$K\;\sigma\;\varphi$ is $\sigma(\trz(\rlz{\varphi}{K}))$,
and \isn{zf\_syntax.zf\_rep}~\ldots~$\varphi$ and
\isn{zf\_syntax.zf\_ac}~\ldots\ are the replacement axiom at $\varphi$
and the axiom of choice of the source calculus.

\medskip\noindent\textbf{\cref{thm:univ-top} (At the levels $n \geq 1$, each axiom instance is satisfied by some universe).}
\isastmt{gtg-ent-top-models-c}
\isastmt{gtg-ent-univ-models-c}

\medskip\noindent\textbf{\cref{thm:univ-sound} (No contradiction under the level hypotheses).}
\emph{Reading the statements.}  \isn{gtg\_sound} is stated in the locale \isn{gtg\_modelN}
and is printed in locale form.
\isastmtLoc{gtg-sound+1}
\isastmt{gtg-zero-fin-consistent}

\medskip\noindent\textbf{\cref{thm:univ-true} (Under the fixed-point hypothesis without infinity, a universe is a Tarski model of the \zfc\ family).}
Printed with the proof or the definitions: \isn{gtg\_univ\_zfc\_true} in Appendix~\ref{sec:app-univ:sem}.
\emph{Reading the statements.}  Both
statements of the theorem are stated in the locale \isn{gz\_fpmodel\_core}, and each is
printed in locale form, the first with its proof and the second here.
\isastmtLoc{gtg-chain-top-zfc+1}

\medskip\noindent\textbf{\cref{thm:univ-nonder} (No universe without infinity).}
Printed with the proof or the definitions: \isn{gtg\_hf\_no\_univF}, \isn{gtg\_zero\_fin\_not\_T} in Appendix~\ref{sec:app-univ:nonder}.
\emph{Reading the statements.}  \isn{hmem} is Ackermann's membership on HOL's
natural numbers, \isn{gml\_uZF} is $\UnvF$ at variable~$0$,
\isn{gtg\_exUF} is the sentence $\sex u.\,\UnvF(u)$, and the chain
sentence and the universe axiom are printed as for
\cref{def:univ-levels}.
\isastmt{gtg-zero-fin-not-A}
\isastmt{gtg-zero-fin-not-exUF}

\medskip\noindent\textbf{\cref{thm:univ-con} (The \zfc\ checker's consistency sentence with the level's axiom as a row).}
\isastmt{gtg-ConZFC-T}
\isastmt{gtg-ConZFC-T-le}
\isastmt{gtg-ConZFC-A}

\medskip\noindent\textbf{\cref{thm:univ-con-nv} (The extended checker accepts every proof of a contradiction of its source).}
Printed with the proof or the definitions: \isn{gtgc\_accept\_badE} in Appendix~\ref{sec:app-univ:con}.
\emph{Reading the statements.}  In the
displays, the second hypothesis says that the list $Q$ contains the
judgment $\neg(v_0 = v_0)$ at the empty context.
\isastmt{gtg-ConZFC-T-nonvac}
\isastmt{gtg-ConZFC-A-nonvac}

\paragraph{\Cref{sec:tcalc}.}

\medskip\noindent\textbf{The term model (\cref{sec:tcalc:tm}).}
\emph{Reading the statements.}  \isn{gtm\_gred} is the reflexive-transitive closure of
\isn{gtm\_gst}, and \isn{gml\_instO}, \isn{gml\_inst2O} substitute for
the innermost one and two variables.
\isastmt{gtm-gst}
\isastmt{gtm-gnv}

\medskip\noindent\textbf{\cref{thm:tc-eqsub} (Equal elements give equal instances of a type family).}
\isastmt{gml-der-eqSubTy}

\medskip\noindent\textbf{\cref{thm:tc-pres} (Presupposition).}
Printed with the proof or the definitions: \isn{gml\_der\_pres} in Appendix~\ref{sec:app-types:pres}.

\medskip\noindent\textbf{\cref{thm:tc-peano4} (Peano's fourth axiom with a universe).}
\isastmt{gml-uex-peano4}

\medskip\noindent\textbf{\cref{thm:tc-phi} (Smith's two-valued interpretation).}
\emph{Reading the statements.}  \isn{gml\_derF}~$n$ is the calculus at the
flag $n$ ($\Mc$ when $n$ is true, $\Mfin$ when it is false), and
\isn{gml\_der} is $\Mc$.
\isastmt{gml-phi-no-neg-id}
\isastmt{gml-phi-peano4}
\isastmt{gml-phi-consistent}

\medskip\noindent\textbf{\cref{thm:tc-smith} (Into the explicit transcription).}
Printed with the proof or the definitions: \isn{gms\_gml\_smith} in Appendix~\ref{sec:app-types:smith}.
\isastmt{gms-gmu-smith}

\medskip\noindent\textbf{\cref{thm:tc-smitha} (Ours and the Church-style variant).}
\isastmt{gmsa-gml-iff}
\isastmt{gmsa-gmu-iff}

\medskip\noindent\textbf{\cref{thm:tc-phi-smith} (The two-valued interpretation of the transcriptions).}
\emph{Reading the statements.}  \isn{gms\_der\_noU} is $\TTln$, and \isn{gms\_jEl}~False (resp.\
\isn{gmsa\_jEl}~False) abbreviates the derivability of an element
judgment in $\TTsn$ (resp.\ $\TTan$), the flag False selecting the
calculus without universe rules.
\isastmt{gms-phi-consistent-lax}
\isastmt{gms-phi-consistent-strict}
\isastmt{gmsa-phi-consistent}
\isastmt{gms-phi-no-neg-id-lax}
\isastmt{gms-phi-no-neg-id-strict}
\isastmt{gmsa-phi-no-neg-id}
\isastmt{gms-phi-peano4-lax}
\isastmt{gms-phi-peano4-strict}
\isastmt{gmsa-phi-peano4}

\medskip\noindent\textbf{\cref{thm:tc-tm-eval} (Evaluation in the term model).}
\emph{Reading the statements.}  \isn{gtm\_gstS}$^{**}$ is the reflexive-transitive closure of the step
extended by reduction under a successor, and \isn{gtm\_num}~$k$ is the
numeral $\Sx^k\,0$.
\isastmt{gtm-eval}
\isastmt{gtm-eval-red}
\isastmt{gtm-num-inj}

\medskip\noindent\textbf{\cref{thm:tc-tm-con} (Consistency by the term model).}
\isastmt{gtm-no-id01}

\medskip\noindent\textbf{\cref{thm:tc-tm-smith} (The transcriptions in the term model).}
\emph{Reading the statements.}  \isn{gms\_jEl}~False
and \isn{gms\_jElEq}~False abbreviate derivability of an element
judgment and of an element equation in $\TTsn$ (\isn{gmsa\_jEl} and
\isn{gmsa\_jElEq} in $\TTan$), \isn{gtm\_nv} is evaluation on the
type-free terms, and \isn{gtm\_snum}~$k$ is the numeral $\Sx^k\,0$
there.
\isastmt{gtm-strict-no-0eqS}
\isastmt{gtm-strict-no-id01}
\isastmt{gtm-strict-eval-unique}
\isastmt{gtm-strict-eval-eq}
\isastmt{gtm-strict-num-inj}
\isastmt{gtm-church-no-0eqS}
\isastmt{gtm-church-eval}

\paragraph{\Cref{sec:tsets}.}

\medskip\noindent\textbf{The rules of the indexed universes (\cref{sec:tsets:tower}).}
\emph{Reading the statements.}  The bound is an
extended natural number \isn{nb}, the flag is $F$, and
\isn{gmt\_der}~$b$ and \isn{gmt\_der\_fin}~$b$ are the calculus at
the bound $b$ with and without the natural numbers.
\isastmt{gmt-d-cU}
\isastmt{gmt-d-cUT}
\isastmt{gmt-d-cum}
\isastmt{gmt-d-cumT}
\isastmt{gmt-d-cumEq}

\medskip\noindent\textbf{\cref{thm:ts-con} (Consistency under the fixed-point hypothesis).}
Printed with the proof or the definitions: \isn{gml\_sets\_consistent} in Appendix~\ref{sec:app-types:con}.

\medskip\noindent\textbf{\cref{thm:ts-con-cm} (Consistency under the class hypothesis).}
Printed with the proof or the definitions: \isn{gml\_sets\_consistent\_cm} in Appendix~\ref{sec:app-types:con}.

\medskip\noindent\textbf{\cref{thm:ts-con-rel} (Consistency relative to \gminus).}
Printed with the proof or the definitions: \isn{gml\_sets\_rel\_consistent} in Appendix~\ref{sec:app-types:con}.

\medskip\noindent\textbf{\cref{thm:ts-fin} (Consistency without the natural numbers).}
Printed with the proof or the definitions: \isn{gml\_sets\_fin\_consistent}, \isn{gml\_sets\_fin\_neq} in Appendix~\ref{sec:app-types:con}.

\medskip\noindent\textbf{\cref{thm:ts-univ} (Consistency with one universe, under a model hypothesis).}
Printed with the proof or the definitions: \isn{gml\_u\_consistent}, \isn{gml\_u\_fin\_consistent} in Appendix~\ref{sec:app-types:con}.

\medskip\noindent\textbf{\cref{thm:ts-tower-emb} (The bound, and $\Mu$ as the calculus with one indexed universe).}
\isastmt{gmt-derF-mono}
\isastmt{gmt-derF-inf-iff}
\isastmt{gmt-of-gmu}
\isastmt{gmt-one-iff}

\medskip\noindent\textbf{\cref{thm:ts-tower-reduce} (The reduction to a level).}
Printed with the proof or the definitions: \isn{gmt\_gtg\_reduce}, \isn{gmt\_gtg\_reduce\_fin} in Appendix~\ref{sec:app-univ:types}.

\medskip\noindent\textbf{\cref{thm:ts-tower-con} (Consistency under the level hypotheses).}
\isastmt{gmt-consistent-N}
\isastmt{gmt-chainW-def}
\isastmt{gmt-consistent-W}
\isastmt{gmt-consistent-A}

\medskip\noindent\textbf{\cref{thm:ts-tower-zero} (No universe, no natural numbers).}
\isastmt{gmt-zero-fin-consistent}

\medskip\noindent\textbf{\cref{thm:ts-tower-self} (Self-membership of a universe code).}
\isastmt{gmt-gtg-self}
\isastmt{gmt-no-self-N}
\isastmt{gmt-no-self-W}

\paragraph{\Cref{sec:one}.}

\medskip\noindent\textbf{\cref{thm:one} (One system).}
\emph{Reading the statements.}  \isn{gtg\_ent}~\isn{UNIV}~\isn{TwA} is $\vdash^{1}$.  In \isn{hyb1\_types}, the first line is the interface (the locale
predicate \isn{gml\_nat} at the system's derivability).  \isn{hyb1\_sound\_full} is printed in locale form.
\isastmt{hyb1-zfc}
\isastmt{hyb1-ConUA}
\isastmt{hyb1-types}
\isastmt{hyb1-sound}
\isastmtLoc{hyb1-sound-full+1}

\paragraph{\Cref{sec:tcodes}.}

\medskip\noindent\textbf{\cref{thm:tk-host} (The host locale's assumptions).}
Printed with the proof or the definitions: \isn{gmk\_host\_axioms\_def} in Appendix~\ref{sec:app-hyp}.

\medskip\noindent\textbf{\cref{thm:tk-guard} (The trivial guard).}
\isastmt{gml-derGF-True}

\medskip\noindent\textbf{\cref{thm:tk-pos} (Positivity of source types).}
\isastmt{gml-pos}

\medskip\noindent\textbf{\cref{thm:tk-rimhost} (The former-parametric interface).}
Printed with the proof or the definitions: \isn{rim\_host\_axioms\_def}, \isn{rim\_host\_top\_axioms\_def} in Appendix~\ref{sec:app-hyp}.

\medskip\noindent\textbf{\cref{thm:tk-total} (Closed readings and totality).}
\isastmt{gmk-closed-El}
\isastmt{gmk-total-N}
\isastmt{gmk-total-fun}

\medskip\noindent\textbf{\cref{thm:tk-codeval} (The numeral value of the compiled code).}
Printed with the proof or the definitions: \isn{gmk\_codeval\_fun} in Appendix~\ref{sec:app-codes:val}.

\medskip\noindent\textbf{\cref{thm:tk-totall} (A quantified totality sentence in \rga).}
Printed with the proof or the definitions: \isn{gmk\_total\_fun\_all} in Appendix~\ref{sec:app-codes:val}.
\emph{Reading the statements.}  \isn{gml\_derP} is $\Mpos$,
\isn{gpg\_ctl\_PiNN} is the type $\NT \to \NT$, $\mathbf A$ is \rga's
universal quantifier, \isn{gmkC}~(\isn{gms\_erO}~$f$)~[] is $\Ccl{f}$,
\isn{dper}~\isn{DN} is $\per{\NT}$, \isn{cmApp} is the machine's
application node $\bullet$, and \isn{cmNum}~$\mathbf v_0$ is
the numeral code of the bound variable.

\medskip\noindent\textbf{\cref{thm:tk-con} (Consistency of the sub-calculus).}
Printed with the proof or the definitions: \isn{gmk\_consistent} in Appendix~\ref{sec:app-codes:val}.

\medskip\noindent\textbf{\cref{thm:tk-nonpos} (No closed element of $(\NT \to \NT) \to \NT$ in $\Mpos$).}
Printed with the proof or the definitions: \isn{gpg\_ctl\_no\_el\_nonpos} in Appendix~\ref{sec:app-codes:front}.

\medskip\noindent\textbf{\cref{thm:tk-gmahost} (The second host locale).}
Printed with the proof or the definitions: \isn{gma\_host\_def} in Appendix~\ref{sec:app-hyp}.

\medskip\noindent\textbf{\cref{thm:tk-perB} (Every relation instance is decided).}
Printed with the proof or the definitions: \isn{gma\_per\_B}, \isn{gma\_host\_top} in Appendix~\ref{sec:app-codes:guards}.

\medskip\noindent\textbf{\cref{thm:tk-totalT} (Totality at $\NT$).}
\isastmt{gma-total-N}

\medskip\noindent\textbf{\cref{thm:tk-om} (The omega assumption).}
Printed with the proof or the definitions: \isn{gma\_omhost\_axioms\_def} in Appendix~\ref{sec:app-hyp}.

\medskip\noindent\textbf{\cref{thm:tk-codevalT} (Unique numeral values).}
Printed with the proof or the definitions: \isn{gma\_val\_unique}, \isn{gma\_codeval\_N} in Appendix~\ref{sec:app-codes:val}.
\isastmt{gma-codeval-fun}

\medskip\noindent\textbf{\cref{thm:tk-nowit} (\oga has no witness property).}
\isastmt{oga-no-witness-property}

\medskip\noindent\textbf{\cref{thm:tk-conT} (Consistency of the universe-free calculus).}
Printed with the proof or the definitions: \isn{gma\_consistent} in Appendix~\ref{sec:app-codes:val}.

\medskip\noindent\textbf{\cref{thm:tk-codeval-rga} (Unique numeral values of the compiled code, derived in \rga).}
Printed with the proof or the definitions: \isn{gpg\_codeval\_N\_rga} in Appendix~\ref{sec:app-codes:val}.
\isastmt{gpg-codeval-fun-rga}

\medskip\noindent\textbf{\cref{thm:tk-ex} (Examples).}
\isastmt{gma-ex-app-one}
\isastmt{gpg-ctl-T-codeval}
\isastmt{gpg-ctl-refute-PiF}

\paragraph{\Cref{sec:rimp}.}

\medskip\noindent\textbf{The scope of the rule-by-rule locale (after \cref{thm:sri-pgh}).}
\isastmtLoc{sri-not-gsem-sound+1}

\medskip\noindent\textbf{The diagonal term (\cref{sec:rimp:price}).}
\isastmt{gmdD-def}
\isastmt{gmd-D-eq}

\medskip\noindent\textbf{The schema restricted to closed well-formed theorems (after \cref{thm:rga-rosser}).}
\isastmt{rga-rosser-nonrec-ent-closed}

\medskip\noindent\textbf{\cref{thm:sri-tab} (The table predicate at the numeral order).}
Printed with the proof or the definitions: \isn{sri\_sv\_def}, \isn{sri\_ante\_gd} in Appendix~\ref{sec:app-hyp}; \isn{sri\_tab\_numI} in Appendix~\ref{sec:app-rimp:host}.
\emph{Reading the statements.}  The statements are the slot level, the fourth condition as the host's facts use it, and
the four conditions as the premises of \isn{sri\_tab\_numI}; Appendix~\ref{sec:app-rimp:param} is the key to their
parameters and identifiers.

\medskip\noindent\textbf{\cref{thm:sri-tab-lv} (Tables without self-mention).}
Printed with the proof or the definitions: \isn{sri\_tab\_lv\_axioms\_def} in Appendix~\ref{sec:app-rimp:host}; \isn{sri\_tab\_scanI} in Appendix~\ref{sec:app-hyp}.
\emph{Reading the statements.}  The first premise of \isn{sri\_tab\_scanI}, \isn{sri\_ord}~\isn{sR}, says that the
comparisons of the order package are closed and well formed.  The identifiers are read in
Appendix~\ref{sec:app-rimp:param}.

\medskip\noindent\textbf{\cref{thm:sri-empty} (The empty table is \rga).}
\emph{Reading the statements.}  The last printed line is the top
evaluation of \cref{sec:rimp:eval}, with the level table at the numeral
order (\isn{sri\_nlt}); the printed lines show the empty list of side
premises (Appendix~\ref{sec:app-rimp:param}).
\isastmt{sri-empty-eq}

\medskip\noindent\textbf{\cref{thm:sri-clause} (The clause and the level table).}
Printed with the proof or the definitions: \isn{sri\_clause\_I}, \isn{sri\_clause\_E}, \isn{sri\_L\_def}, \isn{sri\_lev\_def}, \isn{sri\_lev\_num}, \isn{sri\_T\_unf} in Appendix~\ref{sec:app-rimp:eval}.
\emph{Reading the statements.}  \isn{sri\_node}~$r~\psi~k~\vec n$ says that $k$ is a
constant of rank $r$, $\vec n$ has its arity, and its antecedent at the
numerals of $\vec n$ is $\psi$; \isn{sri\_slots}~$r~\psi$ is the set of
slot levels of the nodes of rank $r$ that produce $\psi$ in this sense,
and \isn{sri\_mins}~$r~\psi$ the set of those slot levels below which,
in the reading \isn{slt}~$r$, the set has no member; \isn{lam} is a level; \isn{rko}~$L~K~s$
is the value judgment at level parameter $L$, admitted set $K$ and step
count $s$; and \isn{sri\_Lat}~\isn{lam} is the level parameter of \cref{sec:rimp:eval},
the level table below \isn{lam} and ``true'' elsewhere.
The level \isn{sri\_lev} is printed twice: as defined, at an order
package, and at the numeral order (the premise of
\isn{sri\_lev\_num}), where it is the least slot level; at the numeral
order the middle case of the definition does not arise.

\medskip\noindent\textbf{\cref{thm:sri-Ltop} (The level table is truth at the top).}
Printed with the proof or the definitions: \isn{sri\_L\_iff\_top} in Appendix~\ref{sec:app-rimp:levels}.

\medskip\noindent\textbf{\cref{thm:sri-compat} (Without self-mention the levels are the ranks).}
Printed with the proof or the definitions: \isn{sri\_LO\_agree}, \isn{sri\_LO\_top} in Appendix~\ref{sec:app-rimp:levels}.
\emph{Reading the statements.}  The statements are printed in locale form,
with the locale \isn{sri\_host\_lv} of a valued host at a table without
self-mention as their hypothesis; the second prints the two top
evaluations as the value judgment \isn{rko} at the two level tables
with every constant admitted.  Both hold at every list of side
premises, so they print the variable \isn{bnd}
(Appendix~\ref{sec:app-rimp:param}).

\medskip\noindent\textbf{\cref{thm:sri-sound} (Soundness).}
Printed with the proof or the definitions: \isn{sri\_sound\_axioms\_def} in Appendix~\ref{sec:app-hyp}; \isn{sri\_sound\_noX} in Appendix~\ref{sec:app-rimp:sound}.
\emph{Reading the statements.}  The statement \isn{sri\_sound\_noX} has the premise
\isn{sri\_ordv}~\isn{slt}~\isn{sR} that the package is valued, which
holds at the numeral order (\cref{thm:sri-ord}).  In
\isn{sri\_prf\_sound}, the invariant \isn{sri\_owsjt} takes the
reading \isn{slt} as a parameter because the top evaluation's level
table depends on it.

\medskip\noindent\textbf{\cref{thm:sri-true} (Derivability is truth).}
Printed with the proof or the definitions: \isn{sri\_complete\_open} in Appendix~\ref{sec:app-rimp:compl}.

\medskip\noindent\textbf{\cref{thm:sri-cons} (Consequences of soundness).}
Printed with the proof or the definitions: \isn{sri\_no\_contra}, \isn{sri\_not\_all\_witness} in Appendix~\ref{sec:app-rimp:cons}.

\medskip\noindent\textbf{\cref{thm:sri-ri} (Internalized entailment).}
Printed with the proof or the definitions: \isn{sri\_ri\_iff}, \isn{sri\_ri\_not\_refuted} in Appendix~\ref{sec:app-rimp:cons}.

\medskip\noindent\textbf{\cref{thm:sri-pg} (The host meets the certificate interface).}
Printed with the proof or the definitions: \isn{sri\_cert\_iface\_def}, \isn{sri\_pg} in Appendix~\ref{sec:app-rimp:cons}.

\medskip\noindent\textbf{\cref{thm:sri-pgh} (At tables computable on codes, the host is proof-grounded).}
\isastmt{sgm-pg-def}
\isastmtLoc{sgm-noX-pg+1}
\isastmtLoc{sri-base-omega-true+1}

\medskip\noindent\textbf{\cref{thm:sri-bad} (Without a table condition, $0 = 1$).}
Printed with the proof or the definitions: \isn{sri\_bad\_bot}, \isn{sri\_bad\_not\_gd}, \isn{sri\_bad\_not\_tab} in Appendix~\ref{sec:app-rimp:control}.
\emph{Reading the statements.}  \isn{sri\_bad\_not\_gd} is printed for every order package whose reading
is irreflexive at the slot's value, as $<$ is, and \isn{sri\_bad\_not\_tab}
says that the data are a table at no order package.

\medskip\noindent\textbf{\cref{thm:sri-curry} (The fixed point is no number).}
Printed with the proof or the definitions: \isn{sri\_cfix\_no\_value}, \isn{sri\_cfix\_not\_N} in Appendix~\ref{sec:app-rimp:control}.

\medskip\noindent\textbf{\cref{thm:grk-tabdef} (The type-layer table).}
Printed with the proof or the definitions: \isn{grk\_imp\_def}, \isn{grk\_E\_def}, \isn{grk\_ar\_def}, \isn{grk\_lv\_def}, \isn{grk\_ante\_def} in Appendix~\ref{sec:app-rimp:tab}.

\medskip\noindent\textbf{\cref{thm:grk-tab} (A table without self-mention, and a sound host).}
Printed with the proof or the definitions: \isn{grk\_tab\_lv}, \isn{grk\_tab}, \isn{grk\_sound}, \isn{grk\_consistent} in Appendix~\ref{sec:app-rimp:tab}.
\emph{Reading the statements.}  The first two statements have the premise
\isn{sri\_ord}~\isn{sR}, that the comparisons of the order package are closed and well formed;
soundness is printed at the numeral order
(\isn{sri\_nlt}, \isn{sri\_nR}; \cref{def:sri-ord}).

\medskip\noindent\textbf{\cref{thm:grk-read} (The third instance).}
Printed with the proof or the definitions: \isn{grk\_rim\_host\_top}, \isn{grk\_soundT\_El} in Appendix~\ref{sec:app-rimp:read}.

\medskip\noindent\textbf{\cref{thm:grk-codeval} (Numeral values in the host).}
Printed with the proof or the definitions: \isn{grk\_total\_N}, \isn{grk\_codeval\_N}, \isn{grk\_codeval\_fun} in Appendix~\ref{sec:app-rimp:val}.
\emph{Reading the statements.}  \isn{gpg\_ctl\_PiNN} abbreviates the type $\NT \to \NT$,
\isn{gmlPi gmlNat gmlNat}.

\medskip\noindent\textbf{\cref{thm:grk-codeval-rga} (Unique numeral values of the compiled code, derived in \rga: a second proof).}
Printed with the proof or the definitions: \isn{grk\_codeval\_N\_rga}, \isn{grk\_codeval\_fun\_rga} in Appendix~\ref{sec:app-rimp:val}.

\medskip\noindent\textbf{\cref{thm:grk-total} (A quantified totality sentence in the host).}
Printed with the proof or the definitions: \isn{grk\_total\_fun\_all} in Appendix~\ref{sec:app-rimp:val}.
\emph{Reading the statements.}  \isn{grk\_ent} is derivability in $\rgaRIM$, and
the rest is read as for \cref{thm:tk-totall}; \isn{rga.gmd\_tot\_closed} is stated for every
code.
\isastmt{grk-total-fun-all-wft}

\medskip\noindent\textbf{\cref{thm:grk-con} (Consistency of the universe-free calculus, a second proof).}
Printed with the proof or the definitions: \isn{grk\_consistent\_calc} in Appendix~\ref{sec:app-rimp:val}.

\medskip\noindent\textbf{\cref{thm:grk-ex} (An example).}
Printed with the proof or the definitions: \isn{grk\_ex\_app\_zero} in Appendix~\ref{sec:app-rimp:val}.

\medskip\noindent\textbf{\cref{thm:grk-curry} (The fixed point at the product former).}
Printed with the proof or the definitions: \isn{grk\_curry\_no\_value}, \isn{grk\_curry\_not\_N}, \isn{grk\_curry\_former\_not\_derivable}, \isn{grk\_curryN\_former\_not\_derivable}, \isn{grk\_curry\_hyp\_bot} in Appendix~\ref{sec:app-rimp:curry}.
\emph{Reading the statements.}  The first
statement is at the top evaluation, whose level table is the one at
the numeral order (\isn{sri\_nlt}).

\medskip\noindent\textbf{\cref{thm:gmd-nottot} (\rga\ does not derive the totality sentence of the compiled code of the diagonal term).}
\isastmt{gmd-inst}
\isastmt{gmd-true}
\isastmt{gmd-host-tot}

\medskip\noindent\textbf{\cref{thm:gmd-codeval} (The machine value at numerals).}
\isastmt{gmd-codeval-any}
\isastmt{gmd-codeval}

\medskip\noindent\textbf{\cref{thm:gmd-any} (Every presentation in $\Mc$).}
\isastmt{gmd-not-tot-any}
\isastmt{gmd-not-all-fun}
\isastmt{gmd-not-pos-any}
\isastmt{gmd-not-pos}

\medskip\noindent\textbf{\cref{thm:sri-halt} (Enumerability, recursiveness and the halting family).}
Printed with the proof or the definitions: \isn{ofam\_def}, \isn{ouniv\_def} in Appendix~\ref{sec:app-rimp:re}.
\isastmt{renp-def}
\isastmt{recs-def}
\isastmt{diagK-def}

\medskip\noindent\textbf{\cref{thm:sri-tabre} (Tables computable on codes).}
Printed with the proof or the definitions: \isn{sri\_tab\_re\_axioms\_def} in Appendix~\ref{sec:app-hyp}.

\medskip\noindent\textbf{\cref{thm:sri-re} (Enumerability).}
Printed with the proof or the definitions: \isn{n2pr\_rkr\_der}, \isn{rkr\_entails\_re} in Appendix~\ref{sec:app-rimp:re}.

\medskip\noindent\textbf{\cref{thm:sri-gap} (A gap at the halting family).}
Printed with the proof or the definitions: \isn{rkr\_halting\_undecided}, \isn{rkr\_no\_biv}, \isn{rkr\_ati\_not\_admissible} in Appendix~\ref{sec:app-rimp:gap}.
\emph{Reading the statements.}  The Isabelle locale of these facts is \isn{sri\_tab\_rev}; the
enumerability facts of \cref{thm:sri-re} are in \isn{sri\_tab\_re}, at
any package.

\medskip\noindent\textbf{\cref{thm:sri-univ} (The universal table).}
Printed with the proof or the definitions: \isn{rku\_tab\_lv}, \isn{rku\_tab}, \isn{rku\_tab\_re} in Appendix~\ref{sec:app-rimp:univ}.
\emph{Reading the statements.}  The statements have the premise
\isn{sri\_ord}~\isn{sR}, that the comparisons of the order package are closed and well formed.

\medskip\noindent\textbf{\cref{thm:sri-noati} (One index for every table without self-mention).}
Printed with the proof or the definitions: \isn{sri\_halting\_undecided\_uniform}, \isn{sri\_no\_ati\_uniform}, \isn{sri\_ati\_not\_admissible} in Appendix~\ref{sec:app-rimp:univ}.
\emph{Reading the statements.}  The hypothesis
\isn{sri\_tab\_lv} says that the data are a table without self-mention;
the package parameters \isn{slt} and \isn{sR} are free there.

\medskip\noindent\textbf{\cref{thm:grk-noati} (At the type-layer table: an underived bivalence instance, and totality induction is not admissible).}
Printed with the proof or the definitions: \isn{grk\_no\_ati}, \isn{grk\_ati\_not\_admissible} in Appendix~\ref{sec:app-rimp:univ}.

\medskip\noindent\textbf{\cref{thm:grk-re} (The type-layer table is computable on codes).}
Printed with the proof or the definitions: \isn{grk\_tab\_re}, \isn{n2pr\_grk\_der}, \isn{grk\_entails\_re}, \isn{grk\_re\_not\_recs} in Appendix~\ref{sec:app-rimp:direct}.

\medskip\noindent\textbf{\cref{thm:sri-undec} (Derivability is not recursive).}
Printed with the proof or the definitions: \isn{rkr\_diagK\_iff}, \isn{rkr\_not\_recs}, \isn{sri\_noX\_not\_recs}, \isn{grk\_not\_recs} in Appendix~\ref{sec:app-rimp:undec}.
\emph{Reading the statements.}  \isn{sri\_noX\_not\_recs} is for a table at a valued
package (its premise \isn{sri\_ordv}~\isn{slt}~\isn{sR};
\cref{def:sri-ord}).

\medskip\noindent\textbf{\cref{thm:rga-rosser} (Non-recursiveness for sets containing \rga's theorems and no contradictory pair).}
Printed with the proof or the definitions: \isn{rga\_rosser\_nonrec}, \isn{rga\_rosser\_nonrec\_ent}, \isn{rga\_thm\_nonrec} in Appendix~\ref{sec:app-rimp:rosser}.
\emph{Reading the statements.}  \isasymlbrace$c$\isasymrbrace\ is the code $\quo{c}$ of
the expression $c$, $\vdash$ is \rga's derivability, \isn{rsxA} and
\isn{rsxB} are the sets $A$ and $B$ of the proof idea of the theorem, and
\isn{rsxT}~$x$ is the sentence $T_x$.

\medskip\noindent\textbf{\cref{thm:sri-rosser} (The schema at the hosts).}
Printed with the proof or the definitions: \isn{rkr\_rosser\_not\_recs}, \isn{sri\_noX\_rosser\_not\_recs}, \isn{rku\_rosser\_not\_recs}, \isn{grk\_rosser\_not\_recs} in Appendix~\ref{sec:app-rimp:rosser}.
\emph{Reading the statements.}  \isn{rkr\_rosser\_not\_recs} is printed in locale form, with the
soundness locale \isn{sri\_sound} as its hypothesis, and \isn{sri\_noX\_rosser\_not\_recs} has
the premise \isn{sri\_ordv}~\isn{slt}~\isn{sR} that the package is
valued (\cref{def:sri-ord}).  \isn{prf\_derives.entails}~(\isn{sri\_host.sri\_derives}~$E$~\textit{ar}~\textit{ante}~$X$~$(\lambda\_\ \_.\ [\,])$)
is derivability in the host at the table with constants $E$, arity
\textit{ar} and antecedent \textit{ante} (\textit{lv} is the rank
function), with the extra step $X$
(\isn{sri\_noX}: none) and with no side premises
(Appendix~\ref{sec:app-rimp:param}); \isn{rku\_E}, \isn{rku\_ar} and \isn{rku\_ante}
are the universal table, and \isn{grk\_ent} is derivability in
$\rgaRIM$.

\medskip\noindent\textbf{\cref{thm:grk-sep} (What \oga\ and \ati\ derive and $\rgaRIM$ does not).}
Printed with the proof or the definitions: \isn{grk\_vs\_oga}, \isn{grk\_vs\_ati} in Appendix~\ref{sec:app-rimp:univ}.
\emph{Reading the statements.}  \isn{grk\_vs\_ati} is in locale form, with the
locale \isn{gcalc\_ati} of a calculus with \rga's rules and \ati\ as
its hypothesis.

\medskip\noindent\textbf{\cref{thm:grk-univread} (The reading at the universal table).}
Printed with the proof or the definitions: \isn{rku\_soundT} in Appendix~\ref{sec:app-rimp:univ}.

\paragraph{\Cref{sec:pgfront}.}

\medskip\noindent\textbf{\cref{thm:pf-pib} (The interface at the hereditarily finite sets).}
\isastmt{gpg-pib-hf}

\medskip\noindent\textbf{\cref{thm:pf-fin} (Reading $\Mfin$ in every calculus with \rga's rules).}
\isastmt{gpg-fin-El-hf}
\isastmt{gpg-fin-ElEq-hf}
\isastmt{gpg-fin-neq-hf}

\medskip\noindent\textbf{\cref{cor:pf-adopt} (Proof-groundedness, disjunction, witnesses, no fiction).}
\isastmt{pgf-adr-pg-re}
\isastmt{pgf-adi-pg-re}
\isastmt{pgf-adr-disj-prop}
\isastmt{pgf-adr-not-all-witness}
\isastmt{pgf-adr-no-fict}

\medskip\noindent\textbf{\cref{thm:pf-adopt-sep} (Adoption and consistency sentences).}
\isastmt{adr-separation}
\isastmt{adi-ConIGA}
\isastmt{adi-ConRGA}
\isastmt{adi-separation-RGA}

\medskip\noindent\textbf{\cref{thm:pf-hc} (A membership that is not derived decided, between two elements of the core).}
Printed with the proof or the definitions: \isn{pgf2\_in\_HC}, \isn{pgf2\_mem\_B\_iff}, \isn{pgf2\_hcMem\_undecided}, \isn{pgf2\_rga\_hcMem\_undecided} in Appendix~\ref{sec:app-codes:front}.
\isastmt{pgf2-iga-hcMem-undecided}

\medskip\noindent\textbf{\cref{thm:pf-curry} (Curry: a former with unrestricted introduction derives $0 = 1$).}
Printed with the proof or the definitions: \isn{gpg\_rimp\_core\_axioms\_def}, \isn{gpg\_rimp\_axioms\_def} in Appendix~\ref{sec:app-hyp}; \isn{gpg\_curry}, \isn{gpg\_rimp\_core\_imp} in Appendix~\ref{sec:app-codes:front}.

\medskip\noindent\textbf{\cref{thm:pf-inf} (A separated subset of $\NT$ with a decided equation).}
\emph{Reading the statements.}  The
statements are printed in locale form: the interface without the
natural numbers is the locale \isn{gml\_pib}, and the interface with
infinity is \isn{gml\_nat}.
\isastmtLoc{gpg-sep-eq-dec+1}
\isastmtLoc{gpg-inf-ne0-neq+1}
\isastmtLoc{gpg-inf-refl-eq+1}

\section{Artifact}
\label{sec:app-artifact}

Every theorem of this paper, as distinct from its remarks, arguments
and predictions, is checked in Isabelle/HOL~\cite{nipkow02isabelle}
with Isabelle2025-2, at the tag \artifacttag of the project
repository.  No session in the
closure of the paper's sessions enables \texttt{quick\_and\_dirty}, and
no theory in it declares an axiom.  One test theory of the
host \rgaRI, \isn{RK\_Check3}, reads three definitional
axioms through the kernel's axiom reader, for \cref{thm:sri-bad}; the
reading fails unless each axiom is the registered definition of its
constant.

A result stated in a locale holds under the locale's assumptions,
and several results are stated in locales.  Some locales are interpreted at the
paper's instances: the host locale of \cref{sec:tcodes} at \rga (the
positivity guard; \isn{gmkR}) and at \oga (arithmetic totality and
omega-soundness; \isn{gOh}, \isn{gOm}); the former-parametric
interface \isn{rim\_host} at the type-layer host (\isn{gK}, from
\isn{grk\_rim\_host}); the generic layer of
\cref{sec:tsets} at the hereditarily finite sets of every calculus with
\rga's rules (\isn{gpgH}); and the rule locales \isn{gml\_rules} and
\isn{gml\_urules} also at the pair readings of \isn{GMS\_Gen}, whose
targets are the explicit transcription and $\TTa$ (\isn{gmsLR},
\isn{gmsUR}, \isn{gmsaLR}, \isn{gmsaUR}), and \isn{gml\_rules} at the
term model of \cref{sec:tcalc:tm} (\isn{gtmLA}, \isn{gtmLR}).  For the others, the locale
predicate is proved at the instance, as a theorem: the generic layer at
the set calculus (\isn{gml\_nat\_gzf}); the bundles of the set packages
at the set calculus at every tag set that has their tags
(\isn{gzf\_gzfW}, \isn{gzf\_gzfW\_fin}); the unguarded
former-parametric interface at the type-layer host
(\isn{grk\_rim\_host\_top}) and at the universal host
(\isn{rku\_read\_rim\_host\_top}); the table and host locales of
\cref{sec:rimp} at the empty table, at the one-constant and the
two-rank tables of the checks (\isn{sri\_host\_empty},
\isn{sri\_host\_tiny}, \isn{sri\_host\_two}), at the type-layer table
(\isn{grk\_tab}) and at the universal table (\isn{rku\_tab}), the last
two also as tables without self-mention (\isn{grk\_tab\_lv},
\isn{rku\_tab\_lv}); the
soundness locale at every table with no extra step
(\isn{sri\_sound\_noX}); and the computable-table locale at the
universal and the type-layer tables (\isn{rku\_tab\_re},
\isn{grk\_tab\_re}).  The data of \cref{thm:sri-bad} meet every
condition but the table condition and are no table (\isn{sri\_bad\_conds},
\isn{sri\_bad\_not\_gd}, \isn{sri\_bad\_not\_tab}).  No table with
self-mention is constructed in the sessions of this paper: every
instance of the table locale there is a table without self-mention
(the companion paper constructs tables with guarded
self-mention~\cite{siga-paper}).  The locale of computable tables with
a valued order package, in which the host is proof-grounded
(\isn{sri\_tab\_rev}, \cref{thm:sri-pgh}), is proved at the type-layer
table (\isn{grk\_tab\_rev}).  Some locales have no instance in the
development: the model hypotheses with infinity of \cref{sec:price}
(\cref{sec:price:inst}), the level hypotheses with a universe of
\cref{sec:univ:sem} (\isn{gtg\_modelN} at a positive number,
\isn{gtg\_modelN\_core} at a positive number, \isn{gtg\_modelA}) and
the omega-sequence hypothesis of \cref{sec:tsets:tower}
(\isn{gmt\_modelW}), and the locale of the unrestricted rule-implication,
which by \cref{thm:pf-curry} has no instance over \rga; that is the
content of the theorem.

Most theories are written by hand; some are produced by scripts kept
beside them, in the \texttt{tools} directory of their session.  In
\isn{RGA\_SRI}, four of the seven theories ported from \rga's
evaluation and proof theories (\isn{RK\_HStep}, \isn{RK\_Cong},
\isn{RK\_Truth}, \isn{RK\_Step}) and the 42 rule lemmas of
\isn{RK\_Host} are regenerated exactly from the current sources by
\texttt{mk\_hstep.py}, \texttt{mk\_cong.py}, \texttt{mk\_step.py} and
\texttt{gen\_rules.py}.  The other three, \isn{RK\_Eval},
\isn{RK\_Compl} and \isn{RK\_Subst}, were produced by
\texttt{mk\_eval.py}, \texttt{mk\_compl.py} and \texttt{mk\_subf.py}
from extracts of \rga's theories that are not in the repository, so
they cannot be regenerated from it; like every theory, they are
checked when their session is built.  In \isn{GMT\_Sets}, the rule
table of the calculus with indexed universes and the case lists of the
bound and embedding theorems (\isn{GMT\_Syntax}, \isn{GMT\_Bound},
\isn{GMT\_Emb}) are generated by \texttt{gen\_gmt.py} from the rule
table of $\Mc$ and $\Mu$.  The statements displayed under the theorems are
generated from the statement session of \cref{sec:app-sessions}
and are not edited by hand.

From the repository root, one command builds the statement
session and the sessions that hold the paper's results and test
theories:
\begin{quote}\raggedright\small
\texttt{isabelle build -d hol GML\_PG PG\_Frontier GML\_SRI\_RE
GML\_SRI\_Diag RGA\_DFrag GZF\_HFM GZF\_RE GZF\_Hilbert GZF\_TC\_Hilbert
GZF\_ConZF\_Exact IGA\_Univ GML\_TM RGA\_Strength
GTG\_Con GMT\_Sets GZF\_SatAx Hybrids\_ATI Hybrids\_Zermelo
Hybrids\_Paper\_Statements}
\end{quote}
A session named in the command is built with every theory of its
\texttt{theories} list, and so is each of its ancestors; of a session
named only in a \texttt{sessions} clause, only the theories that are
imported are loaded.  So the command processes every test theory that
the paper cites, among them \isn{CX\_Check2}, \isn{HFM\_Check},
\isn{GZS\_Check}, \isn{GPG\_Check2}, \isn{RK\_Check3},
\isn{GRK\_Same}, \isn{GRK\_TotCheck}, \isn{GMD\_Check}, \isn{GTM\_Check},
\isn{RGA\_Rosser\_Check}, \isn{SATX\_Check}, \isn{GTGC\_Check} and
\isn{GMT\_Check}, and every theory that holds a result of
\cref{sec:app-results}.

The mechanization and the drafting of the text were done with substantial assistance from Claude
models from Anthropic, under the direction and review of the author,
as the AI disclosure in the introduction states; the author bears sole
responsibility for the claims.

\clearpage
\sloppy
\section*{The Proof Appendices: The Key Theorems in Detail}
\label{sec:app-proofs}

The five appendices below give, for the key theorems of the paper
other than \cref{thm:one} and the theorems of \cref{sec:rimp:price}
(Appendix~\ref{sec:app-results} names the sessions of those), the
statement as it stands in the Isabelle sources with every hypothesis, the
definitions it rests on, and the proof as numbered steps that follow the
mechanized proof.  Each induction's motive is written out, the hardest case
is worked, and the routine cases are listed by name with what closes them.
A reader re-mechanizing a proof in another assistant should find in its
steps the lemmas they would need.  The appendices are written for a
competent Master's or early PhD student without logic expertise.  Isabelle
names appear throughout, in \textsf{sans serif}, so that each step can be
found in the sources.

Some of the mechanized proofs are too large to transcribe: a rule induction
with dozens of generated cases, or a theory produced by a script from
another.  Such a unit is marked a \emph{structured sketch}: it states the
induction and its motive, names the family of case lemmas and what
generates it, and works the cases that carry the idea; it claims no more
than that.  Where a proof rests on machinery that a companion paper's
appendix already transcribes, the appendix here transcribes only the part
specific to this paper and cites the rest by its title there.
Appendix~\ref{sec:app-sets} treats the set calculus
(\cref{sec:gzf,sec:transl,sec:price,sec:adopt}),
Appendix~\ref{sec:app-types} the type calculi and their reading at sets
(\cref{sec:tcalc,sec:tsets}), Appendix~\ref{sec:app-codes} the reading at
codes and the frontier (\cref{sec:tcodes,sec:pgfront}), and
Appendix~\ref{sec:app-rimp} the strict rule-implication and the host
$\rgaRI$ (\cref{sec:rimp}), and Appendix~\ref{sec:app-univ} the levels
with universes and the type calculus with indexed universes
(\cref{sec:univ,sec:tsets:tower}).  Every statement proved here is a theorem of Isabelle/HOL,
a classical fact about the systems; where a step is a derivation inside
one of the systems, the system is named.

\paragraph{Common vocabulary: codes and syntax.}
Every syntactic object has a numeric \emph{code}; \isn{decode} inverts
the coding on its range and returns an unspecified default elsewhere.
The \emph{numeral} of $n$ is the expression $\mathbf 0$ under $n$
successors.  $\langle x, y\rangle$ is the Cantor pairing of two numbers,
with projections \isn{cpx} and \isn{cpy}.  Variables are de~Bruijn
indices, and a substitution is a function from indices to expressions,
applied simultaneously.  An expression is \emph{well-formed} (\isn{wft})
when it is built correctly from the constructors of the signature at
hand, and \emph{closed} when no variable occurs free.  In \rga and
above, $t \cdot u$ is application, $\lambda$ binds index $0$, and
$\mathbf A \cdot u$ is the universal statement of a family $u$, with
\emph{instances} $u$ applied to numerals.  The existential is the
negated universal of the negated family.

\paragraph{Judgments and derivations.}
$\Gamma \vdash c$ is derivability of $c$ from the finite set $\Gamma$ of
hypotheses in the system named.  A derivation is a \emph{proof list}: a
finite list of judgments, newest first, each obtained by one step of the
system's step relation from earlier entries; a list all of whose entries
are so obtained is \emph{valid}.  ``Induction on the proof list'' is
induction on its length.  The judgment $t\,\mathsf N$ says that $t$
denotes a number, and $\varphi\,\mathsf B$ that $\varphi$ is
\emph{decided}: by definition it is $\varphi \lor \neg\varphi$.  The
calculi layered over \rga (the set calculus, the type calculi) are
inductive predicates whose rule tables are generated; ``rule induction''
is induction over such a predicate.

\paragraph{Computability.}
A function on numbers is \emph{primitive recursive} in the sense of the
predicate \isn{n2pr} (for two-place functions).  A set of numbers is
\emph{recursive} (\isn{recs}) when a terminating primitive recursive step
function decides it, and a predicate is \emph{recursively enumerable}
(\isn{renp}; ``in the project's sense'' in the companion papers) when it is the domain of such a step
function, which by Kleene's normal form theorem is the usual notion (a
standard fact, not mechanized here; \cref{thm:gzf-re}).  \isn{diagK} is the diagonal halting set, which is not
recursive.

\paragraph{Dependency cones.}
The \emph{dependency cone} of a theorem is the set of mechanized facts
its proof uses, directly or through other facts.  Test theories compute
cones at build time and compare them against lists of facts that must
or must not occur.  Where a claim says that a fact is not in a cone,
a test theory named with the claim checks the listed facts, unless the
claim says that it rests on a reading of the proof.

\section{The Set Calculus: Proofs}
\label{sec:app-sets}

This appendix gives the proofs behind \cref{sec:gzf,sec:transl,sec:price,sec:adopt}.
It has five parts: the enumerability of the calculus
(\cref{sec:app-sets:re}), the translation of the coded \zf\ and \zfc\
calculus (\cref{sec:app-sets:transl}), soundness under the hypotheses about
a structure of sets, with the ladder between the hypotheses and the
consistency of the calculus without infinity (\cref{sec:app-sets:sound}),
the satisfaction term (\cref{sec:app-sets:sat}), and the consistency
sentence with its exactness (\cref{sec:app-sets:con}).  The satisfaction
term comes before the consistency sentence because the sentence's
derivation uses it.  The translation, the ladder, the hereditarily finite
instance and satisfaction are given with every induction, motive and hard
case worked; their routine parts (the axiom-instance lemmas other than
replacement, the step cases of the translation that are one rule each, and
the inversions of satisfaction other than the quantifier's) are summarized.
Enumerability,
soundness and the consistency sentence are structured sketches in the
sense of the preamble: their mechanized proofs are rule inductions with
dozens of generated cases, or folds over tables of 26 rows, and only the
cases that carry an idea are worked.

\paragraph{Conventions.}
The concrete calculus is the inductive predicate \isn{gzf\_ent};
$\Gamma \vdash_{\mathit{gp}} c$ stands for $\isn{gzf\_ent}\;\mathit{gp}\;\Gamma\;c$,
and $\vdash$ alone for the entailment of whatever locale is in force.  Most
lemmas are proved once in a locale of the set interface of
\cref{sec:base:sets} and instantiated at \isn{gzf\_ent}: \isn{gcalc\_sig}
carries \rga's rules over a signature (a well-formedness predicate $W$
and a head step), \isn{gcalc\_sig\_nind} adds number induction at every
body of the signature, \isn{gsetW} adds the twelve core rules of the set
interface, and the package locales \isn{gsetW\_ext}, \isn{gsetW\_sep},
\isn{gsetW\_rep}, \isn{gsetW\_choice}, \isn{gsetW\_sati},
\isn{gsetW\_inf} and their siblings add one package each.  The bundle
\isn{gzfW} is the union of the core with extensionality, the empty set,
pairing, union, power set, separation, replacement, the bounded rule,
$\in$-induction at decided bodies, choice, set-level totality, infinity and
conversion; \isn{gzfW\_fin} drops infinity, and \isn{gzfW\_core} drops
infinity and $\in$-induction at decided bodies.  The lemma
\isn{gzf\_gzfW} interprets \isn{gzfW} at $\vdash_{\mathit{gp}}$ when
$\PSati, \PInf \in \mathit{gp}$, and \isn{gzf\_gzfW\_fin} interprets
\isn{gzfW\_fin} when $\PSati \in \mathit{gp}$.

A well-formed context $\Delta$ is an \emph{extension} of $\Gamma$ when every
$\varphi$ with $\Gamma \vdash \varphi$ has $\Delta \vdash \varphi$.  Many lemmas
below are stated \emph{relative to the extensions} of a context: their
premises are asked only at extensions, which is what an eigenvariable rule
in the shape of \isn{gs\_wpI\_all} supplies.  That rule (in
\isn{GSet\_Iface}) derives $\Gamma \vdash \sall\,\lambda.\,b$ from
$\Delta \vdash b[x]$ at every extension $\Delta$ of $\Gamma$ and every $x$ with
$\Delta \vdash x \jS$; its proof picks a variable fresh for $\Gamma$ and $b$,
takes $\Delta = (v_j \jS), \Gamma$, and closes with the eigenvariable rule
\isn{gs\_allI\_fr}.  For a list $ts = [t_0, \dots, t_{n-1}]$ of
expressions, $\isn{gzms}\;ts$ is the substitution that sends $v_i$ to
$t_i$ for $i < n$ and $v_{n+j}$ to $v_j$; $\varphi[ts]$ is its
application, and $\varphi[x]$ for the instance $\isn{bsub}\;x\;\varphi$ of a
body at the bound index.

\subsection{Enumerability (structured sketch)}
\label{sec:app-sets:re}

\begin{thm}[Derivability is by proof lists and is enumerable; classical]
For every tag set $\mathit{gp}$, context $\Gamma$ and conclusion $c$,
$\Gamma \vdash_{\mathit{gp}} c$ holds exactly when some valid proof list of the step
relation $\isn{gzf\_derives}\;\mathit{gp}$ contains the judgment
$\Gamma \vdash c$; and the set of numbers $z$ such that the conclusion decoded from the
second Cantor projection of $z$ is derivable at $\mathit{gp}$ from the
context decoded from the first is recursively enumerable in the mechanized sense (\cref{thm:gzf-re}).
\isastmt{gzf-ent-iff-entails}
\isastmt{gzf-ent-re}
\thmnames{\isn{gzf\_ent\_iff\_entails}, \isn{gzf\_ent\_re}}{}
\end{thm}

This is \cref{thm:gzf-re}.  The first statement is in the locale \isn{rga},
the second is global; $\isn{prf\_derives.entails}\;D\;\Gamma\;c$ says that
some list that is valid for the step relation $D$ ends in $\Gamma \vdash c$
(the proof-list layer of the session \isn{GD}, theory \isn{Proof}).

\paragraph{The step relation.}
A \emph{row} is one clause of \isn{gzf\_ent} read in proof-list form: the
clause $\isn{gz\_}R$ becomes a predicate $\isn{gzc\_}R\;P\;\Gamma\;c$ that
holds when $c$ and $\Gamma$ have the shape of the clause's conclusion and
every premise of the clause is a judgment of the list $P$ (theory
\isn{GZRE\_Clauses}).  The row drops the clause's tag.  For instance
\[
  \isn{gzc\_gs\_sep\_S}\;P\;\Gamma\;c \iff \exists a\,f.\;
  c = (\ssep(a, f))\jS \;\wedge\; (\Gamma \vdash a\jS) \in P \;\wedge\;
  (\Gamma \vdash \isn{gzBall}\;a\;(\lambda.\,((\uparrow\!f)\cdot v_0)\,\jbool)) \in P.
\]
\rga's own step relation \isn{derives} (whose rules are also named
\isn{pr\_}$\ast$, in \isn{RGA}; they are not the rules of the source
calculus of \cref{sec:app-sets:transl}) covers 30 of the 85 clauses
verbatim.  The other 55 clauses have rows: the twelve clauses of \rga's
rules whose side conditions mention the signature (substitution,
hypothesis, explosion, the two disjunction introductions, equality
substitution, the elimination of $\bot\,\jnat$, conversion in its four
forms, and recursion at a successor), the twelve core rules of the set interface,
and the 31 clauses of the packages.  The step relation is
\begin{align*}
  \isn{gzf\_derives}\;\mathit{gp}\;P\;\Gamma\;c \iff{}&
  \isn{derives}\;P\;\Gamma\;c \;\vee\; \isn{gzp\_core}\;P\;\Gamma\;c \;\vee\;
  \isn{gzp\_gsetW}\;P\;\Gamma\;c \\ & {}\vee (\PNind \in \mathit{gp} \wedge
  \isn{gzp\_nind}\;P\;\Gamma\;c) \;\vee\; \cdots \;\vee\; (\PRecS \in
  \mathit{gp} \wedge \isn{gzp\_recs}\;P\;\Gamma\;c),
\end{align*}
nineteen disjuncts: \rga's relation, the signature rows of \rga's rules
(\isn{gzp\_core}), the rows of the set interface's twelve core rules
(\isn{gzp\_gsetW}),
and one disjunct per package, each the disjunction of its rows, behind its
tag when it has one (\isn{GZRE\_Step}).

\paragraph{Proof.}
\begin{enumerate}
\item \emph{Derivability gives a proof list} (\isn{gzf\_ent\_entails}).
  Rule induction on $\Gamma \vdash_{\mathit{gp}} c$, with motive
  \emph{$\isn{prf\_derives.entails}\;(\isn{gzf\_derives}\;\mathit{gp})\;\Gamma\;c$}.
  The 85 cases are the generated lemmas $\isn{gze\_}R$ (\isn{GZRE\_Equiv}),
  each one application of the combination lemma \isn{gzf\_byI}: if every
  judgment of a finite list $J$ of premises is entailed, and every list
  containing $J$ makes $\Gamma \vdash c$ one step of the relation, then
  $\Gamma \vdash c$ is entailed.  The combination lemma
  (\isn{prf\_derives\_mono.gzre\_entails\_byI}, \isn{GZRE\_Kit}) appends the
  premises' proof lists (\isn{valid\_appendI}), which is sound because the
  step relation is monotone in the set of the list, and adds the conclusion
  at the head.  The one step is \isn{gz\_dI\_rga} with \rga's rule for the
  30 verbatim clauses, and $\isn{gz\_dI\_}R$ with the introduction form
  $\isn{gzc\_}R\isn{\_I}$ for the others.  The cases are uniform except
  substitution: the row $\isn{gzc\_ir\_sub1}$ asks the premise's conclusion
  to be well formed (the detector at the extended signature tests it), so
  $\isn{gze\_ir\_sub1}$ takes $W\,c$ as a premise, and the induction case
  supplies it by \isn{gzf\_wff}: every derivable conclusion is well formed.
\item \emph{A valid list lists derivable judgments} (\isn{gzf\_valid}).
  Induction on the proof list, with motive \emph{every judgment of $P$ is
  derivable at $\mathit{gp}$}.  A new head judgment is one step from the
  tail; the nineteen disjuncts are discharged as follows.  \rga's relation:
  \isn{rga\_derives\_gzf}, a case analysis on \isn{derives} with 42 cases,
  each closed by the clause of the same name through $\isn{wft} \subseteq
  \isn{wftx}\;\isn{gzE}$ and \isn{hstep\_hstepx}.  Each package disjunct:
  $\isn{gzp\_}X\isn{\_sound}$, which splits into the rows'
  $\isn{gzc\_}R\isn{\_sound}$, each the clause $\isn{gz\_}R$ applied to the
  derivable premises; a tagged disjunct carries its tag, which is the
  clause's guard.  Then \isn{gzf\_ent\_iff\_entails} combines steps 1 and
  2 through \isn{prf\_derives.entails\_provesE}.
\item \emph{The step relation is primitive recursive}
  (\isn{n2pr\_gzf\_derives}, \isn{GZRE\_PR}): the function
  $\langle P, \Gamma\rangle, c \mapsto$ (the code of the truth value of
  $\isn{gzf\_derives}\;\mathit{gp}\;P\;\Gamma\;c$), with $P$, $\Gamma$, $c$
  decoded from the arguments (\isn{try\_rule}), is \isn{n2pr}.  Each row
  $\isn{gzc\_}R$ has a detector $\isn{gzd\_}R$, a predicate of the same
  arguments, with $\isn{n2pr\_gzd\_}R$ (its coded form is primitive
  recursive) and $\isn{gzd\_}R\isn{\_iff}$ (the detector and the row agree).
  The proof unfolds the disjunction, replaces every row by its detector,
  and closes by \isn{n2pr\_or}, \isn{n2pr\_and}, \rga's \isn{n2pr\_derives}
  and \isn{n2pr\_const} for the tag tests, which are constants at a fixed
  tag set.  The detectors come in families.
  \begin{itemize}
  \item \emph{Family A} (32 rows, \isn{GZRE\_RowsA}): every datum of the
    rule is read off the conclusion by a fixed path of destructors.  The
    detector of separation's sethood rule is
    \[
      \isn{gzd\_gs\_sep\_S}\;P\;\Gamma\;c \iff c = (\ssep(a', f'))\jS
      \wedge (\Gamma \vdash a'\jS) \in P \wedge (\Gamma \vdash
      \isn{gzBall}\;a'\;(\lambda.\,((\uparrow\!f')\cdot v_0)\,\jbool)) \in P,
    \]
    with $a' = \isn{gzq\_apA}\;(\isn{gzq\_apF}\;(\isn{gzq\_apA}\;c))$ and
    $f' = \isn{gzq\_apA}\;(\isn{gzq\_apA}\;c)$: it recomputes the conclusion
    and every premise from the data and tests equality and list
    membership.  Its \isn{n2pr} fact is one \isn{intro} over the constructor
    rules of \isn{GZRE\_Kit} (\isn{n2pr\_gzSepI}, \isn{n2pr\_gzBallI}, \ldots),
    the destructors and \isn{n2pr\_prf\_contains}; its agreement is two lines,
    by the projection equations \isn{gzq\_gs\_sep\_S}.
  \item \emph{Family B} (11 rows, \isn{GZRE\_RowsB}): a datum hidden from the
    conclusion is read off a premise found by a bounded search over the
    list, through the search harnesses of \isn{GA\_Primrec}
    (\isn{bounded\_rule2} and its siblings); for explosion the harness
    searches two judgments $c_1, c_2$ of the list at the conclusion's
    context with $c_1 = \neg c_2$.
  \item \emph{By hand} (12 rows, \isn{GZRE\_RowsH}): $\in$-induction at every
    body, whose eigenvariable index is searched below the code of the premise
    that carries it (family C); the bounded rule, whose datum is read through
    a template destructor and an unlift (family D); substitution, equality
    substitution, number induction at every body and the hypothesis rule,
    whose detectors are the generic locales of \isn{GA\_Primrec} interpreted at
    the extended well-formedness \isn{gzW} (family E); substitution of
    set-equals and the negated set quantifier's elimination, copies of
    \rga's detectors at the set constructors (family F); two premise-search
    rows (union's and separation's membership eliminations); one
    premise-context row (the set quantifier's introduction); and one row,
    separation's membership introduction, whose detector reads every datum
    off the conclusion and recomputes all premises without a search.
  \end{itemize}
  The well-formedness \isn{wftx}\;$E$ and the head step \isn{hstepx}\;$E$ of
  the extended signature, which the side conditions mention, are primitive
  recursive at every finite operator set $E$.  For the well-formedness,
  \isn{GZRE\_Wf} proves it under a primitive recursive membership test for
  $E$ (the premise of \isn{n2pr\_wftxI}), and finiteness supplies that
  test (\isn{n2pr\_mem\_finite}); for the head step,
  \isn{n2pr\_hstepx\_finite} (\isn{GZRE\_Head}, a scripted copy of
  \rga's head reducer).
\item \emph{Enumerability} (\isn{gzf\_entails\_re}, \isn{gzf\_ent\_re},
  \isn{GZRE\_RE}).  Step 3 makes $\isn{gzf\_derives}\;\mathit{gp}$ an instance
  of the locale \isn{prf\_derives\_primrec}, interpreted locally for each
  fixed $\mathit{gp}$.  The step function is
  \[
    \isn{sfPfJ\_gzf}\;x\;y = \begin{cases} 2 & \text{if the list decoded from
    $y$ proves the judgment $\isn{decode}(\isn{cpx}\;x) \vdash
    \isn{decode}(\isn{cpy}\;x)$,} \\ 0 & \text{otherwise,}\end{cases}
  \]
  primitive recursive by \isn{n2pr\_if} and the locale's
  \isn{n2pr\_provesI} at the three decoders \isn{prf\_proof.n2pr\_decode\_inrange},
  \isn{n2pr\_dec\_fset\_cpx} and \isn{n2pr\_decode\_trm\_cpyL}.  Its domain
  ($z$ with some $y$ at which the value is nonzero) is the set of $z$ whose
  decoded judgment is entailed (\isn{sfdomp\_sfPfJ\_gzf}): in one direction
  the witness $y$ decodes to a proof, in the other the code of the proof is
  a witness.  \isn{renpI} gives \isn{gzf\_entails\_re}, and rewriting with
  \isn{gzf\_ent\_iff\_entails} gives \isn{gzf\_ent\_re}.
\end{enumerate}

The decoders return defaults outside their ranges, so a number that does
not code a pair of a context and an expression asks about some default
judgment; the statement is about the decoded pairs, as the theorem says.
The equivalence is between the inductive calculus and a separate step
relation that is primitive recursive; it is not an enumeration read off the
inductive definition.  The tag set is a parameter fixed before the step
function is chosen, so there is one step function per tag set.  The
theories \isn{GZRE\_Clauses}, \isn{GZRE\_RowsA}, \isn{GZRE\_RowsB},
\isn{GZRE\_Step}, \isn{GZRE\_Equiv} and \isn{GZRE\_PR} are generated by the
script \isn{GZF\_RE/tools/gen\_re.py} from the clauses of
\isn{gzf\_ent} in \isn{GZF\_Calc} and the package table
\isn{GZF/tools/table\_full.txt}, which gives each clause its package and
tag; the script also writes the table \isn{GZF\_RE/tools/rows.txt} of the
family of each row.  The families by hand, the kit and the well-formedness and
head-step theories are written by hand.

\subsection{The translation of ZF and ZFC}
\label{sec:app-sets:transl}

\begin{thm}[Well-formed proofs of \zfc\ translate into the set calculus; classical, each conclusion a derivation in \gzf at a tag set with \PSati and \PInf]
Let $\PSati, \PInf \in \mathit{gp}$ and let $P$ be a valid proof list of
the source calculus, for either value of the choice flag, all of whose
judgments are well formed.  For every judgment $\Gamma \vdash c$ of $P$ and
every finite $X$ containing the free variables of $\Gamma$ and $c$,
$S_X \cup \trz[\Gamma] \vdash_{\mathit{gp}} \trz(c)$.  If $c$ is closed and
$\Gamma$ is empty, $\vdash_{\mathit{gp}} \trz(c)$; if $P$ contains
$\neg(v_0 = v_0)$ at the empty context, $\vdash_{\mathit{gp}} 0 = 1$.
\isastmt{gzf-zf-embed}
\isastmt{gzf-zf-embed-closed}
\isastmt{gzf-zf-consistency-transfer}
\thmnames{\isn{gzf\_zf\_embed}, \isn{gzf\_zf\_embed\_closed}, \isn{gzf\_zf\_consistency\_transfer}}{}
\end{thm}

This is \cref{thm:transl-embed,cor:transl-con}.  The statements are in the
locale \isn{rga\_syntax}; $\isn{gzTh}\;X$ is the context $S_X$.

\paragraph{The source calculus.}
The source is the coded classical calculus $\isn{zf\_syntax.derives}$ of
the session \isn{OGA\_ZF}, at fixed codes: negation, disjunction and
equality at \rga's own codes, membership at 10, the universal quantifier at
11 (\isn{GZF\_Tr}).  The abbreviations are $\isn{gzder}\;w$ (the calculus
with choice flag $w$), $\isn{gzvalid}\;w$ (validity of its proof lists) and
\isn{gzprf} (every judgment of the list well formed: \isn{zz\_zwf\_prf}).
Its rules and axioms are transcribed in the sets
paper~\cite{gset-paper}, appendix ``The Classical Model over the Transitive
Core'', subsection ``The object calculus and its satisfaction'', under
their names \isn{pr\_subs}, \isn{pr\_hyp}, \ldots, \isn{pr\_ax}.  The proof
here runs on two copies of that calculus in \isn{GZF\_Embed}: $\isn{gz\_zder}\;D_n\;A_x\;w$,
with the same seventeen rules renamed \isn{zd\_subs}, \ldots, \isn{zd\_ax},
reductio restricted to formulas with $D_n$ and the axiom rule to axioms
with $A_x$; and $\isn{gx\_zder}\;D_n\;A$, renamed \isn{gxd\_subs}, \ldots,
\isn{gxd\_ax}, whose axiom rule admits every $c$ with $A\,c$.  The
existential is written out as $\neg\forall\neg$ in both.  At
$D_n = A_x = \lambda\_.\,\mathrm{True}$ the first copy is the source
(\isn{gz\_derives\_zder}, \isn{gz\_zder\_derives}), and it is the second at
$A = \lambda c.\,\isn{gzaAx}\;w\;c \wedge A_x\,c$ (\isn{gz\_zder\_gx}).  The
second copy exists for the extra atoms of \cref{sec:transl}; with no extra
atom (the locale instance \isn{gx0}) its translation is $\trz$
(\isn{gx\_tr\_empty}), its well-formedness is the source's
(\isn{gxwf\_empty}) and its invariant is the one below
(\isn{gz\_J\_gx0}).

\paragraph{The translation and the invariant.}
$\trz = \isn{gz\_tr}$ (\isn{GZF\_Tr}) is defined by recursion on
expressions: a variable to itself, a membership atom to $\isn{sMem}$, an
equality atom to $\isn{sEq}$, negation and disjunction to \rga's, the
quantifier at code 11 to $\isn{sAll}\,(\lambda\,\cdot)$, and anything else to
$\bot$.  Its laws: every image is well formed (\isn{W\_gz\_tr}), has no free
variable the source lacks (\isn{free\_gz\_tr}), and commutes with every
substitution that is variable-valued on the free variables of a well-formed
formula (\isn{gz\_tr\_subf}, with the instances \isn{gz\_tr\_lift},
\isn{gz\_tr\_sub1\_var}, \isn{gz\_tr\_bsub\_var}); the image of a well-formed
formula all of whose free variables are below $k$ is a pure formula below
$k$ (\isn{gz\_tr\_pure}).  The invariant of the induction is
\[
  \isn{gz\_J}\;\Gamma\;c \iff \text{for every finite $X$ containing the free
  variables of $\Gamma$ and of $c$:}\quad S_X \cup \trz[\Gamma] \vdash \trz(c).
\]
Typing more variables than needed is harmless in one direction and must be
undone in the other.  \emph{Strengthening} (\isn{gz\_strengthen},
\isn{GZ\_Rep}) removes one hypothesis $v_j \jS$ whose variable is free
neither in the rest of the context nor in the conclusion: substitute
$\semp$ for $v_j$ (\isn{ir\_sub1}), which turns the hypothesis into
$\semp\jS$, and cut it with \isn{gs\_emp\_S}.  \isn{gz\_strengthen\_to}
iterates this from any finite typed set $X'$ down to $X$.  Most cases below
work at an enlarged cover and strengthen at the end.

\paragraph{Proof of the theorem.}
\begin{enumerate}
\item \emph{Interpretation.}  $\PSati, \PInf \in \mathit{gp}$ give the bundle
  \isn{gzfW} at $\vdash_{\mathit{gp}}$ (\isn{gzf\_gzfW}).  Each of the three
  statements is the bundle's theorem at this instance
  (\isn{gzfW.gz\_zf\_embed\_unf}, \isn{gz\_zf\_embed\_closed},
  \isn{gz\_zf\_consistency\_transfer}).
\item \emph{The bundle's theorem} (\isn{gzfW.gz\_zf\_embed}).  Turn the
  valid source list into a valid list of $\isn{gz\_zder}\;(\lambda\_.\,\mathrm{True})\;(\lambda\_.\,\mathrm{True})$
  (\isn{gz\_valid\_derives\_zder}) and apply \isn{gz\_zder\_embed}, which
  takes two hypotheses.  NEG, the decidedness of a reductio formula: for a
  well-formed $a$, every well-formed $\Delta \supseteq S_X$ with $X$
  covering the free variables of $a$ has $\Delta \vdash \dec{\trz(a)}$;
  this is \isn{gz\_dec\_tr} (step 5).  AX, the axiom case: every
  well-formed axiom $c'$ of either flag has $\isn{gz\_J}\;\Gamma'\;c'$ at
  every $\Gamma'$; this is \isn{gz\_case\_ax} (step 6).
\item \emph{Induction on the proof list} (\isn{gx\_zder\_embed}, in the
  locale \isn{gx\_empty}, used at the empty family).  Motive: \emph{if $P$ is
  valid for $\isn{gx\_zder}\;D_n\;A$ and all its judgments are well formed,
  then every judgment $\Gamma \vdash c$ of $P$ has $\isn{gx\_J}\;\Gamma\;c$.}
  The empty list has no judgment.  For $(H, d) :: P$, validity gives the
  validity of $P$ and one step $\isn{gx\_zder}\;D_n\;A\;P\;H\;d$; the
  induction hypothesis covers the judgments of $P$, and the step lemma of
  step 4 covers $H \vdash d$, with the well-formedness of $H$ and $d$ from
  \isn{gx\_prf\_memD}.
\item \emph{The step lemma} (\isn{gx\_zder\_step}).  Rule induction on
  $\isn{gx\_zder}\;D_n\;A\;P\;\Gamma\;c$, with motive: \emph{if every judgment
  of $P$ is well formed and satisfies the invariant, and $\Gamma$ and $c$
  are well formed, then $\isn{gx\_J}\;\Gamma\;c$.}  Each of the seventeen
  cases is one lemma $\isn{gx\_case\_}R$ (\isn{GZF\_Cases}, \isn{GZF\_Logic})
  applied to the invariants of the cited premises
  (\cref{sec:app-sets:tab-cases}).  The two hardest are reductio (step 5) and
  the axiom case (step 6, with replacement in \cref{sec:app-sets:rep}).
\item \emph{Reductio} (\isn{gx\_case\_negI} with NEG).  The source rule
  infers $\Gamma \vdash \neg a$ from $a, \Gamma \vdash b$ and $a, \Gamma
  \vdash \neg b$, with $D_n\,a$.  Fix a cover $X$ of the free variables of
  $\Gamma$ and $\neg a$.  The formula $b$ may have free variables outside
  $X$, so choose $k$ with $b$ fresh below $k$ and work at $X' = X \cup
  \{0, \dots, k-1\}$ and $D = S_{X'} \cup \trz[\Gamma]$.  The invariants of
  the premises give $\trz(a), D \vdash \trz(b)$ and $\trz(a), D \vdash
  \neg\trz(b)$.  NEG at $D$ gives $D \vdash \dec{\trz(a)}$.  Then
  \isn{gz\_negI\_shape} derives $D \vdash \neg\trz(a)$: explosion
  (\isn{ir\_negE}) gives $\trz(a), D \vdash \neg\trz(a)$, the hypothesis rule
  gives $\neg\trz(a), D \vdash \neg\trz(a)$, and disjunction elimination on
  $\trz(a) \lor \neg\trz(a)$ closes.  Strengthening removes the typings of
  $X' \setminus X$, none of which is free in $\trz[\Gamma]$ or $\neg\trz(a)$.
  NEG itself is \isn{gz\_dec\_tr}, the instance of \isn{gx\_dec\_tr}: choose
  $k$ with $a$ fresh below $k$, so that $\trz(a)$ is pure below $k$
  (\isn{gz\_tr\_pure}); let $\sigma$ send $v_i$ to $v_i$ for $i \in X$ and
  to $\semp$ otherwise, so that every $\sigma(v_i)$ is derivably a set in
  $\Delta$ (\isn{gs\_mem\_hyp}, \isn{gs\_emp\_S}); \isn{gz\_decX} gives
  $\Delta \vdash \dec{(\trz(a)[\sigma])}$, and $\sigma$ fixes $\trz(a)$ because
  it fixes its free variables (\isn{gzk\_subf\_id\_on}).  \isn{gz\_decX} is
  an induction on the pure formula $\varphi$ (\isn{pure\_fmX.induct}), with
  motive \emph{for every well-formed extension $\Delta$ of a base context
  $\Gamma_0$ and every $\sigma$ whose values below $n$ are derivably sets in
  $\Delta$, $\Delta \vdash \dec{(\varphi[\sigma])}$}, under the premise
  \isn{gx\_XD}\;$\Gamma_0$ that the extra atoms of the family are decided at
  set-typed arguments in every well-formed extension of $\Gamma_0$.  The
  base and the extra atoms are there for languages with more atoms than
  membership and equality; at the empty family, the one used here, there
  are no extra atoms and the premise holds trivially (\isn{gx0\_XD\_triv}).
  Membership and equality atoms are decided by the core rules
  \isn{gs\_memTI} and \isn{gs\_eqTI}; the extra atoms by the premise
  (\isn{gx\_XD\_D}); negation and disjunction preserve
  decidedness (\isn{ir\_negTI}, \isn{ir\_orTI}); the quantifier case
  $\sall\,\lambda.\,p$ applies \isn{gs\_wpI\_all} at the body
  $((\uparrow\lambda.\,p[\sigma^{\uparrow}])\cdot v_0)\,\jbool$: at an extension
  $\Delta'$ and a set $y$, the induction hypothesis at the substitution that
  sends $v_0$ to $y$ and $v_{i+1}$ to $\sigma(v_i)$ gives the decidedness of
  the instance, \isn{gs\_conv\_TB} moves it across the $\beta$-step, and
  set-level totality \isn{gs\_sati} turns the universal of decidedness into
  the decidedness of the universal.  This is the only place where the
  classical content of reductio enters, and the only use of \PSati in the
  logical cases.
\item \emph{The axiom case} (\isn{gz\_case\_ax}, \isn{GZF\_Logic}).  A case
  analysis on $\isn{zf\_axiom}$ (nine cases) closed by one lemma each:
  \isn{gz\_ax\_ext}, \isn{gz\_ax\_pair}, \isn{gz\_ax\_union}, \isn{gz\_ax\_pow},
  \isn{gz\_ax\_inf}, \isn{gz\_ax\_found}, \isn{gz\_ax\_sep}, \isn{gz\_ax\_rep}
  and \isn{gz\_ax\_ac}.  Each axiom lemma has the shape of \isn{gz\_J\_ax}: if
  every well-formed $\Delta$ that types the first $K$ variables derives
  $\trz(c)$, then $\isn{gz\_J}\;\Gamma\;c$ at every $\Gamma$, because the
  context $S_{X \cup \{0,\dots,K-1\}} \cup \trz[\Gamma]$ is such a $\Delta$ and
  strengthening removes the extra typings.  The closed axioms take $K = 0$
  and an instance theorem ``every well-formed context derives the
  translation'': \isn{gs\_zf\_ext\_bati} after \isn{gz\_tr\_ext}
  (extensionality, from the extensionality package and the bounded rule),
  \isn{gz\_pair\_inst}, \isn{gz\_union\_inst}, \isn{gz\_pow\_inst} (power set,
  with inclusion decided by the bounded rule, \isn{gza\_sub\_TB}),
  \isn{gz\_inf\_inst} (the set $\somega$ with its two membership rules,
  the empty set as the empty member of $\somega$, a set with no member by
  \isn{gs\_emp\_S} and \isn{gs\_emp\_nmem}, and membership in
  $x \cup \{x\}$ read as $z \smem x \lor z \seq x$ by
  \isn{gza\_suc\_iff}), \isn{gz\_found\_inst}
  ($\in$-induction at decided bodies, with the decidedness of the
  consequent, a pure formula, from \isn{gz\_dec\_ms}) and \isn{gz\_ac\_inst}
  after \isn{gz\_tr\_ac} (choice in transversal form: under the two
  hypotheses on the family $F$, \isn{gza\_ac\_concl} takes as transversal the
  replacement $\srep(F, \lambda x.\,\sch(\lambda z.\,z \smem x))$ of the family by
  the chosen element of each member, with \isn{gza\_tv}, \isn{gza\_rep\_gate} and
  \isn{gza\_uniq}; the antecedent, a pure formula, is decided by \isn{gz\_dec\_ms}
  and introduced by \isn{ir\_impI\_bool}).
  The schemas take $K = k$ for a matrix fresh below $k$, with $k$ parameters:
  separation by \isn{gz\_sep\_inst\_dec} (the separation former at the
  matrix, whose guard is the decidedness of the pure matrix), replacement in
  \cref{sec:app-sets:rep}.  The target's choice former is used both by the
  choice axiom and by replacement; the choice flag of the source decides
  only whether the choice axiom is an axiom.
\item \emph{The corollaries.}  \isn{gz\_J\_closed}: at $\Gamma = \emptyset$ and
  a closed $c$, the empty cover gives $\vdash \trz(c)$.  \isn{gz\_J\_contra}:
  the invariant of $\emptyset \vdash \neg(v_0 = v_0)$ at the cover $\{0\}$
  gives $v_0\jS \vdash \neg(v_0 \seq v_0)$; the hypothesis gives
  $v_0\jS \vdash v_0\jS$ and \isn{gs\_eq\_refl} gives $v_0\jS \vdash v_0 \seq
  v_0$, so explosion gives every closed well-formed $c$ at the context
  $v_0\jS$, and strengthening removes the typing.  At $c = (0 = 1)$ this is
  the consistency transfer.
\end{enumerate}

\begin{table}[ht]
\centering
\small
\begin{tabular}{@{}>{\raggedright\arraybackslash}p{0.17\linewidth}>{\raggedright\arraybackslash}p{0.21\linewidth}>{\raggedright\arraybackslash}p{0.56\linewidth}@{}}
\toprule
source rule & case lemma & what closes it \\
\midrule
\isn{zd\_hyp} & \isn{gx\_case\_hyp} & \isn{gs\_mem\_hyp}: the translated hypothesis is in the context \\
\isn{zd\_wk1} & \isn{gx\_case\_wk1} & the premise's invariant at the same cover, \isn{ir\_weaken\_sub} \\
\isn{zd\_negI} & \isn{gx\_case\_negI} & worked (step 5) \\
\isn{zd\_dnegE} & \isn{gx\_case\_dnegE} & \rga's \isn{ir\_dnegE} \\
\isn{zd\_disjI1}, \isn{zd\_disjI2} & \isn{gx\_case\_disjI1}, \isn{gx\_case\_disjI2} & \isn{ir\_disjI1}, \isn{ir\_disjI2} \\
\isn{zd\_disjE} & \isn{gx\_case\_disjE} & cover enlarged by the free variables of $a \lor b$; \isn{ir\_disjE1}; strengthening \\
\isn{zd\_eq\_refl} & \isn{gx\_case\_eq\_refl} & the atom is $v_p = v_p$ (\isn{gxwf\_Eq\_var}), $p$ is in the cover, \isn{gs\_eq\_refl} \\
\isn{zd\_eq\_sym} & \isn{gx\_case\_eq\_sym} & \isn{gs\_eq\_sym} \\
\isn{zd\_eq\_trans} & \isn{gx\_case\_eq\_trans} & cover enlarged by the free variables of $b$; \isn{gs\_eq\_trans}; strengthening \\
\isn{zd\_eq\_subs} & \isn{gx\_case\_eq\_subs} & the equation is between variables $v_p, v_q$; $c$ is well formed by \isn{gxwf\_ren\_D}; \isn{gz\_tr\_sub1\_var} commutes; \isn{gs\_eq\_subs}; strengthening \\
\isn{zd\_allI} & \isn{gx\_case\_allI} & cover $\{0\} \cup (X{+}1)$; the translated lifted context is $v_0\jS, \uparrow(S_X \cup \trz[\Gamma])$ (\isn{gzTh\_lift0}, \isn{gz\_tr\_lift\_fset}); \isn{gs\_allI\_open} \\
\isn{zd\_allE} & \isn{gx\_case\_allE} & a well-formed instance is an instance at a variable $v_q$ (\isn{gxwf\_binst\_var}); cover $X \cup \{q\}$; \isn{gs\_allE\_beta} at $v_q\jS$; \isn{gz\_tr\_bsub\_var}; strengthening \\
\isn{zd\_exI} & \isn{gx\_case\_exI} & the same instance at $v_q$; \isn{gz\_ex\_shape\_I}; strengthening \\
\isn{zd\_exE} & \isn{gx\_case\_exE} & cover $X_1 = X \cup \{0,\dots,k-1\}$ for the first premise, $\{0\} \cup (X_1{+}1)$ for the second; \isn{gs\_not\_allE}, \isn{ir\_dnegE}, \isn{ir\_cut}; strengthening \\
\isn{zd\_subs} & \isn{gx\_case\_subs} & well-formedness forces the partial map $M$ to send the premise's free variables to variables (\isn{gxwf\_subf\_var}); a variable-valued total renaming agreeing with $M$ there; \isn{ir\_subf} at the cover $\{0,\dots,k-1\}$; \isn{gzTh\_subf\_var}, \isn{gx\_tr\_fset\_subf}; strengthening \\
\isn{zd\_ax} & AX & \isn{gz\_case\_ax} (step 6) \\
\bottomrule
\end{tabular}
\caption{The seventeen cases of the step lemma \isn{gx\_zder\_step}.  ``Cover''
  is the finite set $X$ of typed variables at which the premises'
  invariants are used; $X{+}1$ is $\{i+1 \mid i \in X\}$.}
\label{sec:app-sets:tab-cases}
\end{table}

\subsubsection{The replacement case}
\label{sec:app-sets:rep}

The source's replacement axiom at a well-formed matrix $\varphi$
(\isn{zf\_rep}) translates to $\isn{gz\_rep\_tau}\;\psi$ with $\psi =
\trz(\varphi)$ (\isn{gz\_tr\_rep}; the definition, in \isn{GZ\_Rep}, is the
de Bruijn image of the source axiom, with the member hole at index 0 and the
image hole at 1).  Write $\psi(u, y)$ for $\psi[u, y]$ and
\[
  \mathit{Fun}(A) = \sall x\,\sall y\,\sall y'.\;(x \smem A \wedge
  \psi(x,y) \wedge \psi(x,y')) \limp y \seq y', \qquad
  R(y,B,A) = \sex x.\;x \smem A \wedge \psi(x,y),
\]
so that the translation is $\sall A.\,\mathit{Fun}(A) \limp \sex B\,\sall
y.\,(y \smem B \liff R(y, B, A))$.

\begin{lem}[The translated replacement axiom is derived; classical]
\label{lem:app-sets:rep}
In \isn{gzfW\_core}, $\isn{gz\_J}\;\Gamma\;(\isn{zf\_rep}\;\varphi)$ for every
$\Gamma$ and every well-formed $\varphi$.  The core of the proof,
\isn{gz\_rep\_inst\_ext}, also in \isn{gzfW\_core}, says: a well-formed context $\Gamma$ derives
$\isn{gz\_rep\_tau}\;\psi$ for a well-formed $\psi$ as soon as, at every extension
$\Delta$ of $\Gamma$, all expressions $u, x, y, A, B$ that $\Delta$
types as sets, and all expressions $a, b$,
\begin{itemize}
\item[(d2)] $\psi(u,y)$ is decided; \quad (dE) $\sex y.\,\psi(x,y)$ is decided; \quad
  (dF) $\mathit{Fun}(A)$ is decided;
\item[(dR)] $R(y, B, A)$ is decided; \quad (sb) $\Delta \vdash a \seq b$ and
  $\Delta \vdash \psi(u, a)$ give $\Delta \vdash \psi(u, b)$.
\end{itemize}
\thmnames{\isn{gz\_ax\_rep}, \isn{gx\_ax\_rep}, \isn{gx\_rep\_inst}, \isn{gz\_rep\_inst\_ext}}{}
\end{lem}

\paragraph{Proof.}
\emph{From the axiom to the core.}  \isn{gz\_ax\_rep} is \isn{gx\_ax\_rep}
at the empty family.  There $\varphi$ is well formed
(\isn{gxwf\_rep\_D}); choose $k$ with $\varphi$ fresh below $k$, so that
$\psi$ is pure below $k+2$ (\isn{gx\_tr\_pure}); \isn{gx\_J\_ax} at $K = k$
reduces the claim to $\Delta \vdash \isn{gz\_rep\_tau}\;\psi$ at every
well-formed $\Delta$ typing $v_0, \dots, v_{k-1}$, which is
\isn{gx\_rep\_inst}.  That lemma applies \isn{gz\_rep\_inst\_ext}.  The four
decidedness obligations hold because $\psi$, $\sex y.\,\psi$ (after the hole
swap \isn{gzsw}), $\mathit{Fun}$ and $R$ are pure formulas with $k$ set-typed
parameters (\isn{pure\_fmX\_gzth}, \isn{pure\_fmX\_gzsw}, \isn{pure\_fmX\_ex}),
so \isn{gz\_decX\_ms} decides them at every extension, with the parameters
typed there because the extension extends $\Delta$.  (sb) is Leibniz's rule at
the image hole (\isn{gx\_inst\_subs}, from \isn{gs\_eq\_subs} at a fresh
variable).

\emph{The core} (\isn{gz\_rep\_inst\_ext}).  Write $f = \lambda u.\,\sch(\lambda
y.\,\psi(u,y))$ (the hole swap makes $y$ the bound variable).  The outer
universal is introduced by \isn{gz\_allI\_ms}: fix an extension $\Delta_0$ of
$\Gamma$ and $A$ with $\Delta_0 \vdash A\jS$.  The seven steps follow the step
comments of the Isabelle proof.
\begin{enumerate}
\item $\Delta_0 \vdash \dec{\mathit{Fun}(A)}$ by (dF).  Let $\Delta_1 =
  \mathit{Fun}(A), \Delta_0$, an extension of $\Gamma$ with
  $\Delta_1 \vdash \mathit{Fun}(A)$ and $\Delta_1 \vdash A\jS$.
\item \emph{The domain} $D = \ssep(A, \lambda x.\,\sex y.\,\psi(x,y))$.  Its
  guard, $\isn{sBall}\;A\;(\lambda.\,(\ldots)\,\jbool)$, comes from (dE) by
  \isn{gz\_sep\_gate\_ext} (\isn{gz\_ballB}, \isn{gs\_ballI}, the decidedness
  moved across a $\beta$-step by \isn{gs\_conv\_TB}); \isn{gs\_sep\_S} gives
  $\Delta_1 \vdash D\jS$.
\item \emph{The image} $B = \srep(D, f)$.  Its guard says that $f\cdot x$ is a
  set at every member $x$ of $D$ (\isn{gz\_rep\_gate\_ext}): \isn{gs\_ballI}
  fixes such an $x$; \isn{gz\_sepD} gives $\sex y.\,\psi(x,y)$; the chosen
  element lemma \isn{gz\_ch\_inst\_ext} gives, with $c =
  \sch(\lambda y.\,\psi(x,y))$, the three facts $c\jS$, $\psi(x, c)$ and
  $f \cdot x \seq c$; and \isn{gs\_eqD1} gives $(f\cdot x)\jS$.  In
  \isn{gz\_ch\_inst\_ext} the choice rules \isn{gs\_ch\_S} and \isn{gs\_ch\_spec}
  need the body decided at every set, from (d2) by \isn{gz\_allB}, and a
  witness, the existential converted to the interface's \isn{sEx} by
  \isn{gz\_ex\_shape\_sEx}; the last fact is \isn{gs\_eq\_conv}, conversion at
  the head step $f \cdot x \leadsto c$, since the redex sits in argument position
  where \rga's conversion rule does not reach.  \isn{gs\_rep\_S} gives
  $\Delta_1 \vdash B\jS$.
\item \emph{The witness.}  By \isn{gz\_exI\_ms} at $B$ it remains to derive
  $\sall y.\,(y \smem B \liff R(y, B, A))$, by \isn{gz\_allI\_ms}: fix an
  extension $\Delta_2$ of $\Delta_1$ and $y$ with $\Delta_2 \vdash y\jS$.  The
  biconditional is introduced by \isn{gs\_iffI} at decided sides: $y \smem B$
  by \isn{gs\_memTI}, $R(y,B,A)$ by (dR).
\item \emph{Left to right}, in $\Delta_3 = (y \smem B), \Delta_2$.
  \isn{gs\_rep\_memD} gives $\isn{sBex}\;D\;(\lambda.\,y \seq f\cdot v_0)$;
  \isn{gz\_bexE\_fr} opens it at an extension $\Delta_4$ with $u$, $u\jS$,
  $u \smem D$ and $y \seq f \cdot u$.  \isn{gz\_sepD} gives $u \smem A$ and
  $\sex y'.\,\psi(u, y')$; \isn{gz\_ch\_inst\_ext} gives $\psi(u, c)$ and
  $f\cdot u \seq c$ for $c = \sch(\lambda y'.\,\psi(u,y'))$; so $y \seq c$
  (\isn{gs\_eq\_trans}), $\psi(u, y)$ by (sb) at $c \seq y$, and $R(y,B,A)$ by
  \isn{gs\_andI} and \isn{gz\_exI\_ms} at $u$.
\item \emph{Right to left}, in $\Delta_3 = R(y,B,A), \Delta_2$.  \isn{gz\_exE\_ms}
  opens $R$ at an extension $\Delta_4$ with $x$, $x\jS$, $x \smem A$ and
  $\psi(x, y)$.  Then $\sex y'.\,\psi(x,y')$ by \isn{gz\_exI\_ms} at $y$,
  $x \smem D$ by \isn{gz\_sepI}, $f\cdot x \smem B$ by \isn{gs\_rep\_memI}, and
  \isn{gz\_ch\_inst\_ext} gives $c\jS$, $\psi(x, c)$ and $f\cdot x \seq c$.
  Three eliminations of $\mathit{Fun}(A)$ (\isn{gz\_allE\_ms} at $x$, $y$, $c$)
  and modus ponens (\isn{ir\_mp}) at $x \smem A \wedge \psi(x,y) \wedge
  \psi(x,c)$ give $y \seq c$, hence $y \seq f\cdot x$, and \isn{gs\_mem\_eqL}
  moves the membership: $y \smem B$.
\item \emph{The implication.}  \isn{ir\_impI\_bool}, \rga's deduction rule at a
  decided antecedent, applied to step 1 and the conclusion of step 4, gives
  $\Delta_0 \vdash \mathit{Fun}(A) \limp \sex B\,\sall y.\,(\ldots)$.
\end{enumerate}
Each guard of a former is a judgment that an earlier step derives: the
domain's guard is (dE), the image's guard is the chosen element of step 3,
the choice rules' guards are (d2) and the witness from separation.  Set-level
totality enters only through the four decidedness obligations, through
\isn{gz\_decX\_ms}.

\subsection{Soundness relative to a structure of sets}
\label{sec:app-sets:sound}

\subsubsection{The evaluation and the semantic judgment}
\label{sec:app-sets:eval}

The semantics (\isn{GZF\_Sem}) is parametric in a HOL type $\mathcal V$ of
sets with a membership relation $\in_{\mathcal V}$ and an interpretation of every
former: \isn{memp}, \isn{mpair}, \isn{muni}, \isn{mpow}, $\isn{msep} :
\mathcal V \to (\mathcal V \to \mathrm{bool}) \to \mathcal V$, $\isn{mrep} : \mathcal V
\to (\mathcal V \to \mathcal V) \to \mathcal V$, $\isn{mch} : (\mathcal V \to
\mathrm{bool}) \to \mathcal V$ and an element \isn{momg}.  A value is $\isn{VN}\;n$
or $\isn{VS}\;x$ for $n \in \snat$, $x \in \mathcal V$; an environment $\rho$
gives every variable a value; $\rho[x]$ is $\isn{case\_nat}\;(\isn{VS}\;x)\;\rho$,
the environment extended at index 0 by the set $x$.  A head is one of \rga's
head shapes ($\lambda$-abstraction, partially applied recursor, $\mathbf A$) or a
set constant applied to fewer arguments than its arity (\isn{XK}).

\paragraph{The one-step operator} (\isn{gzOpH}, \isn{gzOpV}, in the locale
\isn{gzf\_frm}).  Given a candidate head relation $H$ and value relation $V$,
the operator returns the heads and values that one step of evaluation
justifies from them.  The clauses for \rga's syntax are those of \rga's
evaluation (for instance $V\,\rho\,a\,(\isn{VN}\;n)$ gives
$\isn{VN}\;(n+1)$ at $\suc a$; $\mathbf A\cdot u$ has value true when
every $u\cdot\bar n$ has value true, and false when some has value
false).  Four of the clauses for the set constants:
\begin{itemize}
\item \isn{xv\_AllT}, \isn{xv\_AllF}: $\sall\,u$ has value true if
  $V\,\rho[x]\,((\uparrow u)\cdot v_0)\,\mathrm{true}$ for every $x \in \mathcal V$,
  and false if $V\,\rho[x]\,((\uparrow u)\cdot v_0)\,\mathrm{false}$ for some $x$;
\item \isn{xv\_Sep}: $\ssep(a, u)$ has value $\isn{msep}\;A\;P$ if $a$ has value
  $\isn{VS}\;A$, $V\,\rho[x]\,((\uparrow u)\cdot v_0)\,(\isn{VN}\;\ulcorner P\,x\urcorner)$ at
  every member $x$ of $A$, and $P$ is false outside $A$;
\item \isn{xv\_Rep}: likewise with a function $F$ set-valued on $A$ and the
  identity outside;
\item \isn{xv\_Ch}: $\sch(u)$ has value $\isn{mch}\;P$ if the body has value
  $\ulcorner P\,x\urcorner$ at every set $x$ and $P$ holds somewhere.
\end{itemize}
The clauses use $H$ and $V$ only in their premises, and neither
\isn{gzOpH} nor \isn{gzOpV} occurs in a premise, so the two inductive
definitions are not recursive: each is a plain disjunction of cases.  The locale \isn{gz\_fp} assumes a pair $(\isn{gzh}, \isn{gzv})$ that is a
fixed point: closed under the operator and supported by it.  \isn{gz\_det}
adds determinacy (\isn{gz\_det\_excl}: an expression has at most one head or
one value, not both), and \isn{gzf\_evalA} adds the substitution law in the
value direction (\isn{gz\_SL}: at a substitution $\sigma$ and environments
related by \isn{okV}, $\sigma t$ has value $r$ at $\rho_0$ exactly when $t$ has
value $r$ at $\rho$).  HOL's inductive evaluation of the locale \isn{gzf\_eval}
is the instance \isn{ev0} of these locales (\isn{gzf\_eval.gz\_lfp\_inst}): it
is least, and leastness gives the induction rule from which determinacy and
substitution are proved.  The soundness argument below runs in
\isn{gzf\_evalA}; the dependency check \isn{GZS\_Check} tests that none
of its listed leastness facts (the leastness assumptions of
\isn{gz\_lfp}, the induction rule derived from them, the induction and
case rules of the inductive evaluation, and the leastness of
\isn{gz\_alfp} with its induction rule) lies under the soundness
theorems at an abstract evaluation.

\paragraph{The semantic judgment} (\isn{GZS\_Judg}).  Write $\rho \models t$
for $\isn{gzTr}\;\rho\;t$, that is, $\isn{gzv}\;\rho\;t\;(\isn{VN}\;\ulcorner
\mathrm{True}\urcorner)$: \emph{$t$ evaluates to true at $\rho$}.  Then
\[
  \isn{gzJW}\;\Gamma\;c \iff \isn{gzW}\;c \;\wedge\; \forall \rho\,\sigma.\;
  (\forall v.\,\isn{gzW}\,(\sigma\,v)) \wedge (\forall h \in \Gamma.\;
  \rho \models \sigma h) \;\Longrightarrow\; \rho \models \sigma c.
\]
The judgment quantifies over environments and over well-formed substitutions,
closing or not; it is not Tarskian satisfaction of a formula in a structure,
since formulas and set terms are the same expressions and their meaning is
the value an evaluation assigns.  \isn{gzJW\_consistent} shows that
$\isn{gzJW}\;\emptyset\;(0 = 1)$ fails: at $\rho = \lambda\_.\,\isn{VN}\;0$
and the identity substitution, $0 = \suc 0$ evaluates to
$\ulcorner 0 = 1\urcorner$, which is $\ulcorner\mathrm{False}\urcorner$, and
determinacy (\isn{gzv\_unique}) excludes the value true.

\paragraph{The hypotheses.}
The full model (\isn{full\_zf\_model}, \isn{GZS\_Hyp}) is the conjunction of
the packages \isn{zm\_base} (extensionality, and the well-foundedness of
$\in_{\mathcal V}$ in HOL's sense, which quantifies over every HOL predicate), \isn{zm\_empty},
\isn{zm\_pair}, \isn{zm\_union}, \isn{zm\_pow}, \isn{zm\_rep} (at every HOL
function), \isn{zm\_sep} (at every HOL predicate), \isn{zm\_choice} ($P\,x$
implies $P\,(\isn{mch}\;P)$ at every HOL predicate) and \isn{zm\_inf}
(\isn{momg} contains \isn{memp} and is closed under $x \mapsto x \cup \{x\}$);
\isn{zf\_model\_core} drops \isn{zm\_inf}.  The abstract fixed-point
hypothesis \isn{gz\_fpmodel} (\isn{GZS\_Bundle}) is \isn{gzf\_evalA} with
\isn{zm\_ext} (extensionality alone), the empty set, pairing, union, power
set, \isn{zm\_inf}, and five weak packages that ask separation, replacement,
choice and the two $\in$-inductions only at \emph{sections} of the
evaluation.  For instance \isn{gzw\_sepA} asks, at a term $a$ with value
$\isn{VS}\;A$ and a body $f$ decided at every member of $A$,
\begin{align*}
  z \in_{\mathcal V} \isn{msep}\;A\;(\isn{gzSepP}\;\rho\;A\;f) &\iff z \in_{\mathcal V} A
  \wedge \isn{gzSepP}\;\rho\;A\;f\;z, \\ \text{where}\quad \isn{gzSepP}\;\rho\;A\;f\;x
  &\iff x \in_{\mathcal V} A \wedge \rho[x] \models (\uparrow\! f)\cdot v_0,
\end{align*}
and \isn{gzw\_repA} the same at the function $\isn{gzRepF}\;\rho\;A\;f$, the
value of the body at each member, defined with HOL's definite description and
equal to the identity outside $A$.  \isn{gz\_fpmodel\_core} drops
\isn{zm\_inf}.

\subsubsection{Soundness (structured sketch)}
\label{sec:app-sets:soundness}

\begin{thm}[No contradiction under the full model hypothesis and under the fixed-point hypothesis; classical]
Under the full model hypothesis, no tag set derives $0 = 1$.  In the locale
\isn{gz\_fpmodel}, every derivation at every tag set is valid
(\isn{gzf\_ent\_gzJW\_A}) and no tag set derives $0 = 1$.  The second
statement below is stated in that locale and holds under its
assumptions; it is printed in locale form.
\isastmt{gzf-sound}
\isastmtLoc{gzf-sound-A+1}
\thmnames{\isn{gzf\_sound}, \isn{gz\_fpmodel.gzf\_sound\_A}}{}
\end{thm}

This is \cref{thm:price-sound}.  The full-model form is in the locale
\isn{gzf\_eval}, at HOL's inductive evaluation.

\paragraph{Proof.}
\begin{enumerate}
\item \emph{The interfaces at the semantic judgment}
  (\isn{gzf\_ent\_gzJW\_w}, in \isn{gzf\_evalA}, under the hypothesis
  $M = \isn{gz\_fpmodel}$).  Four locale instances at $\vdash \;=\; \isn{gzJW}$:
  \isn{gcalc\_sig\_nind} (\rga's rules with number induction at every body,
  \isn{gzJW\_gcalc\_sig\_nind}, no hypothesis), the bundle \isn{gzfW}
  (\isn{gzJW\_gzfW\_w}, each package from the part of $M$ that its case uses),
  \isn{gsetW\_found} ($\in$-induction at every body, from the weak package
  \isn{gzw\_foundA}) and \isn{gsetW\_recs} (set-valued recursion,
  \isn{gzJW\_recs}, no hypothesis).
\item \emph{The induction.}  Rule induction on $\Gamma \vdash_{\mathit{gp}} c$, with
  motive $\isn{gzJW}\;\Gamma\;c$.  Each of the 85 generated cases is one
  application of the rule of the same name of one of the four instances
  (\verb|rule G.ir_sub1|, \ldots, \verb|rule Z.gs_eq_refl|, \ldots,
  \verb|rule F.gs_found|, \verb|rule R.gs_recs|).  A tag premise such as
  $\PNind \in \mathit{gp}$ is not used: the rules hold at the semantic judgment
  for every tag set.  The theory \isn{GZS\_Sound} is generated by
  \isn{GZF\_Sem/tools/gen\_sound.py} from the clause table of \isn{GZF\_Calc}.
\item \emph{Consistency.}  \isn{gzf\_sound\_w}: a derivation of $0 = 1$ would be
  valid, against \isn{gzJW\_consistent}.  In \isn{gz\_fpmodel},
  \isn{gzf\_sound\_A} is this at the locale's own pair.  \isn{gzf\_sound} under
  \isn{full\_zf\_model} is the instance through \isn{gz\_wmodel\_of}
  (\cref{sec:app-sets:ladder}) at \isn{ev0}, re-exported to \isn{gzf\_eval} by
  the bridge lemmas \isn{gz\_bridge}.
\end{enumerate}
The work is in the per-rule lemmas.  Four representative cases follow;
the rest are routine unfoldings of the operator's clauses.
\begin{itemize}
\item \emph{Number induction at every body} (\isn{sm\_nat\_ind\_any},
  \isn{GZS\_SigModel}).  \rga's 42 rules are proved once in the abstract
  locale \isn{sig\_model} over a signature and a model relation $M\,e\,t\,n$
  (here $M\,\rho\,t\,n \iff \isn{gzv}\;\rho\;t\;(\isn{VN}\;n)$,
  \isn{gz\_sig\_model}).  Given validity of the base $c[0/i]$, of the step
  $i\,\jnat, c, \Gamma \vdash c[\suc i/i]$, and of $a\,\jnat$, with $i$ not free
  in $\Gamma$: fix $e$ and $\sigma$ satisfying $\Gamma$.  The value of $\sigma a$ is
  some $n$.  A HOL induction on $k$ shows $\sigma[i \mapsto \bar k]\,c$ true for
  every numeral $\bar k$: the base from the first premise, the step from the
  second at $\sigma[i \mapsto \bar k]$, whose hypotheses are true because
  $\bar k$ is a number, the induction hypothesis, and $\Gamma$ unaffected by the
  update at $i$.  The congruence axiom \isn{M\_upd} replaces $\bar n$ by $\sigma
  a$, which has the same value.  The body $c$ is arbitrary, sets included,
  because numbers evaluate in $\snat$.
\item \emph{Set-level totality} (\isn{gzJW\_gs\_sati}, \isn{GZS\_Pkg2}; no
  hypothesis).  From the validity of $\sall\,\lambda.\,((\uparrow f)\cdot
  v_0)\,\jbool$: at $\rho$ and $\sigma$ satisfying $\Gamma$, the body has a
  boolean value at every $\rho[x]$.  HOL's excluded middle on ``the body is true
  at every $\rho[x]$'' gives either the value true for $\sall\,\sigma f$
  (\isn{gz\_All\_T}), or an $x$ at which the body is not true, hence false
  (\isn{gz\_dec\_pred}), and the value false (\isn{gz\_All\_F}).  Either way
  $(\sall\,\sigma f)\,\jbool$ is true.
\item \emph{Separation's membership elimination} (\isn{gzJW\_gs\_sep\_memD\_w},
  \isn{GZS\_Pkg}).  From the validity of $a\jS$, of the guard and of $x \smem
  \ssep(a, f)$: at $\rho, \sigma$, the value of $\sigma a$ is some $\isn{VS}\;A$, and
  the guard makes $\sigma f$ decided at every member, so $\ssep(\sigma a, \sigma f)$
  has the value $\isn{msep}\;A\;(\isn{gzSepP}\;\rho\;A\;(\sigma f))$
  (\isn{gz\_sep\_val}, by the clause \isn{xv\_Sep}, with the predicate false
  outside $A$ by the definition of \isn{gzSepP}).  The value $X$ of $\sigma x$ is a
  member of that set; the weak package \isn{gzw\_sepA} at this section gives
  $X \in_{\mathcal V} A$ and the body true at $\rho[X]$, hence $x \smem a$ and
  $f\cdot x$ true (\isn{gz\_Mem\_TI}, \isn{gz\_app\_vinst}).
\item \emph{Consistency itself} (\isn{gzJW\_consistent}), above.
\end{itemize}
Leastness of the evaluation is used nowhere in these cases: the operator's
clauses come from the fixed point, determinacy from \isn{gz\_det\_excl}
(for instance in the definite description of \isn{gzRepF}), and the
substitution of a value for a variable from \isn{gz\_SL}.  Without \PInf,
\isn{gzf\_ent\_gzJW\_fin\_w} runs the same induction under
\isn{gz\_fpmodel\_core}, and the three clauses of $\somega$ are refuted by their
tag premise.

\subsubsection{The ladder of hypotheses}
\label{sec:app-sets:ladder}

\begin{thm}[The ladder of hypotheses, and no contradiction at tier~2; classical]
The full model gives the weak hypothesis at HOL's inductive evaluation (the
printed form, in \isn{gzf\_eval}); the lemma of the same name in \isn{gzf\_evalA}
gives the abstract fixed-point hypothesis at the locale's pair.  In \isn{gzf\_eval}, the full model gives tier~1 of the
class hypothesis at HOL's inductive evaluation with the smallest families of
classes.  In \isn{gzcm\_model1}, tier~1 gives tier~2.  In \isn{gzcm\_model2},
tier~2 gives the abstract fixed-point hypothesis, and no tag set derives $0 = 1$.
The last three statements below hold under the assumptions of their
locales; they are printed in locale form.
\isastmt{gz-wmodel-of}
\isastmt{gzcm-inst1}
\isastmtLoc{gzcm-tier2+1}
\isastmtLoc{gzcm-fpmodel+1}
\isastmtLoc{gzcm-sound2+1}
\thmnames{\isn{gz\_wmodel\_of}, \isn{gzcm\_inst1}, \isn{gzcm\_tier2}, \isn{gzcm\_fpmodel}, \isn{gzcm\_sound2}}{}
\end{thm}

This is \cref{thm:price-ladder}, with the tier-2 consistency of
\cref{thm:price-sound}.  \isn{gz\_wmodel\_of} is in \isn{GZS\_Bundle};
\isn{gzcm\_inst1} is in \isn{GZCM\_Inst}, \isn{gzcm\_tier2} in \isn{GZCM\_Tier1},
\isn{gzcm\_fpmodel} and \isn{gzcm\_sound2} in \isn{GZCM\_Tier2}.

\paragraph{The class hypotheses} (\isn{GZCM\_Cls}).  Classes are HOL predicates
singled out by families $\mathit{ClsS}$ (classes of sets) and $\mathit{ClsR}$
(classes of pairs of sets).  Comprehension \isn{gzcm\_cls} asks: $\lambda x.\,x
\in_{\mathcal V} A$ and the sections $\lambda x.\,\isn{gzv}\;\rho[x]\;t\;r$ and
$\lambda x.\,\isn{gzv}\;(\rho(k := \isn{VS}\;x))\;t\;r$ are classes of sets,
closed under conjunction; $\lambda x\,z.\,x \in_{\mathcal V} A$, $\lambda x\,z.\,z = x$
and $\lambda x\,z.\,\isn{gzv}\;\rho[x]\;t\;(\isn{VS}\;z)$ are classes of pairs,
closed under conjunction and negation.  The set principles \isn{gzcm\_set} ask
separation at every class (\isn{cl\_sep}), replacement at every function whose
graph is a class (\isn{cl\_rep}), $P\,x \Rightarrow P\,(\isn{mch}\;P)$ at every
class (\isn{cl\_ch}) and $\in$-induction at every class (\isn{cl\_ind}).  Tier~2,
\isn{gzcm\_model2}, is \isn{gzf\_evalA} with \isn{gzcm\_cls}, \isn{gzcm\_set}, the
first-order packages and \isn{zm\_inf}.  Tier~1, \isn{gzcm\_model1}, replaces
\isn{gzf\_evalA} by \isn{gzcm\_lfp} (\isn{GZCM\_Ind}): a fixed point least among
the pairs of a third family $\mathit{ClsE}$ that are closed under the operator
(\isn{cE\_least\_h}, \isn{cE\_least\_v}), with four motive pairs assumed to lie
in $\mathit{ClsE}$: the determinacy motive (\isn{cE\_det}), the substitution
motives at the relations \isn{okV} and \isn{okR} (\isn{cE\_slV}, \isn{cE\_slR}),
and the motive of the converse direction (\isn{cE\_slout}).

\paragraph{Proof.}
\begin{enumerate}
\item \emph{Full model to the abstract hypothesis} (\isn{gz\_wmodel\_of}).
  Unfold \isn{gz\_fpmodel} into its parts.  The weak packages come from the
  full laws at the particular sections: \isn{gzw\_sep\_of} from \isn{zm\_sep},
  \isn{gzw\_rep\_of} from \isn{zm\_rep}, \isn{gzw\_ch\_of} from \isn{zm\_choice},
  \isn{gzw\_found\_dec\_of} and \isn{gzw\_found\_of} from the well-foundedness
  in \isn{zm\_base} (HOL's \isn{wf\_induct\_rule}); \isn{zm\_ext\_of\_base}
  gives extensionality; the empty set, pairing, union, power set and
  \isn{zm\_inf} are parts of the full model.  At HOL's inductive evaluation the
  same statement reads as \isn{gz\_wmodel} by the bridge
  \isn{gz\_gz\_wmodel\_bridge}.
\item \emph{Full model to tier~1} (\isn{gzcm\_inst1}, through
  \isn{gzcm\_inst1\_core}).  The families are the smallest ones: \isn{gzcmS} and
  \isn{gzcmR} are inductive predicates whose introduction rules are the closure
  conditions of \isn{gzcm\_cls}, so \isn{gzcm\_cls\_min} holds by those rules;
  $\mathit{ClsE}$ is \isn{ev0.gzcmMotE}, the family of exactly the four motive
  pairs.  (i) \isn{ev0.gzcm\_lfp\_mot}: HOL's inductive evaluation is least among
  all pairs closed under the operator (\isn{gz\_least\_h}, \isn{gz\_least\_v}),
  hence among the pairs of any family, and the four motive pairs belong to
  \isn{gzcmMotE} by its definition.  (ii) \isn{gzcm\_set\_of\_full}: the full laws
  give the set principles at every family, class induction by
  \isn{wf\_induct} at the well-foundedness of \isn{zm\_base}.  (iii) The
  first-order packages, extensionality from \isn{zm\_base}.  (iv) \isn{zm\_inf}
  from the full model.
\item \emph{Tier~1 to tier~2} (\isn{gzcm\_tier2}, through
  \isn{gzcm\_tier2\_core}).  The only missing part is \isn{gzf\_evalA} at the
  tier-1 fixed point (\isn{gzcm\_evalA}).  Leastness among $\mathit{ClsE}$-pairs is
  an instance of GZF\_Sem's leastness among admissible pairs, \isn{gz\_alfp}
  with admissibility $\mathit{ClsE}$, whose induction rule has the
  admissibility of the motive pair as its last premise.  Determinacy is the
  parametric lemma \isn{ga\_det\_excl} at the motive of \isn{cE\_det}
  (\isn{cm\_det\_excl}, giving the sublocale \isn{gz\_det}); the substitution law
  is \isn{ga\_SL} at the motives of \isn{cE\_slR}, \isn{cE\_slV} and
  \isn{cE\_slout} (\isn{cm\_SL}, giving the sublocale \isn{gzf\_evalA}).  The
  comprehension, set principles, first-order packages and \isn{zm\_inf} are
  carried over unchanged.
\item \emph{Tier~2 to the abstract hypothesis} (\isn{gzcm\_fpmodel}, through
  \isn{gzcm\_fpmodel\_core}).  Each weak package is one class principle at one
  class.
  \begin{itemize}
  \item \isn{gzcm\_w\_sep}: \isn{cl\_sep} at $\isn{gzSepP}\;\rho\;A\;f$, a class
    by \isn{cS\_and}, \isn{cS\_mem} and \isn{cS\_sec0} (\isn{cls\_SepP}).
  \item \isn{gzcm\_w\_rep}: \isn{cl\_rep} at the function
    $\isn{gzRepF}\;\rho\;A\;f$.  Where the body is set-valued at every member of
    $A$, the graph of the function equals the class $\isn{gzcmRepG}\;\rho\;A\;f =
    \{(x,z) \mid (x \in_{\mathcal V} A \wedge \isn{gzv}\;\rho[x]\;((\uparrow f)\cdot
    v_0)\;(\isn{VS}\;z)) \vee (x \notin_{\mathcal V} A \wedge z = x)\}$
    (\isn{repF\_graph}: at a member, determinacy \isn{gzv\_unique} identifies the
    value with the description); the graph is a class by \isn{cR\_or},
    \isn{cR\_and}, \isn{cR\_not}, \isn{cR\_mem}, \isn{cR\_sec0} and \isn{cR\_eq}.  No
    choice is used.
  \item \isn{gzcm\_w\_ch}: \isn{cl\_ch} at the true section
    $\lambda x.\,\rho[x] \models (\uparrow f)\cdot v_0$, a class by \isn{cS\_sec0}.
  \item \isn{gzcm\_w\_ind\_dec} and \isn{gzcm\_w\_ind}: \isn{cl\_ind} at the same
    section, respectively at $\lambda x.\,\rho(k := \isn{VS}\;x) \models f\cdot
    v_k$, a class by \isn{cS\_secU}.
  \end{itemize}
  With \isn{zm\_inf}, \isn{gzcm\_fpmodel}.  \isn{gzcm\_sound2} is
  \isn{gz\_fpmodel.gzf\_sound\_A} at it.
\end{enumerate}
No converse of these implications is proved.  The decidedness and
set-valuedness premises of the weak packages are used only by replacement, to
identify the graph.

\subsubsection{Consistency without infinity}
\label{sec:app-sets:hf}

\begin{thm}[Ackermann's coding, and no contradiction without infinity; classical]
The Ackermann coding on $\snat$ satisfies \isn{zf\_model\_core}, and has no
inductive set.  No tag set without \PInf derives $0 = 1$.  No valid proof list,
all of whose judgments are well formed, of the source calculus whose axiom rule
excludes the axiom of infinity contains $\neg(v_0 = v_0)$ at the empty context,
for either value of the choice flag.
\isastmt{hf-model-core}
\isastmt{hf-no-inf}
\isastmt{gzf-fin-consistent}
\isastmt{zf-fin-wf-consistent}
\thmnames{\isn{hf\_model\_core}, \isn{hf\_no\_inf}, \isn{gzf\_fin\_consistent}, \isn{zf\_fin\_wf\_consistent}}{}
\end{thm}

These are \cref{thm:price-hf,thm:price-fin}.  The first two are in
\isn{HFM\_Nat}, which imports only \isn{Main}, \isn{HOL-Library.Nat\_Bijection}
and \isn{GZS\_Hyp}; the last two are in \isn{HFM\_Con}, in \isn{rga\_syntax}.

\paragraph{Proof.}
\begin{enumerate}
\item \emph{The model} (\isn{hf\_model\_core}).  Membership is $x \in_h y \iff$
  bit $x$ of $y$ is set; the formers are $\isn{hemp} = 0$,
  $\isn{hpair}\;x\;y = \isn{set\_encode}\;\{x,y\}$, $\isn{huni}\;x =
  \isn{set\_encode}\,(\bigcup_{u \in \isn{set\_decode}\,x}\isn{set\_decode}\,u)$,
  $\isn{hpow}\;x = \isn{set\_encode}\,(\isn{set\_encode}\,`\,\mathcal
  P(\isn{set\_decode}\,x))$, $\isn{hrep}\;x\;F = \isn{set\_encode}\,(F\,`\,\isn{set\_decode}\,x)$,
  $\isn{hsep}\;x\;P = \isn{set\_encode}\,\{u \in \isn{set\_decode}\,x \mid P\,u\}$,
  and $\isn{hch}\;P = \mathrm{LEAST}\,x.\,P\,x$.  Since $x \in_h y \iff x \in
  \isn{set\_decode}\,y$ (\isn{hmem\_dec}), every package law is
  \isn{set\_encode\_inverse} at a finite set: \isn{hf\_pair}, \isn{hf\_union},
  \isn{hf\_pow} (a subset of a finite set is finite), \isn{hf\_rep}, \isn{hf\_sep};
  \isn{hf\_empty} because $0$ has no bit set; \isn{hf\_choice} by \isn{LeastI}.
  \isn{hf\_base}: extensionality is equality by bits (\isn{bit\_eq\_iff}), and
  membership is well founded because $x \in_h y$ implies $x < y$
  (\isn{bit\_less}: $2^x \le y$), so the relation is contained in $<$
  (\isn{wf\_subset}, \isn{wf\_less}).
\item \emph{No inductive set} (\isn{hf\_no\_inf}).  Suppose $w$ contains $0$ and
  is closed under $s(x) = \isn{huni}\,(\isn{hpair}\;x\;(\isn{hpair}\;x\;x))$.
  Let $s_n = s^n(0)$.  Every $s_n$ is a member of $w$, by induction on $n$.
  $s_n \in_h s_{n+1}$ by the union and pairing laws, so $s_n < s_{n+1}$ by
  \isn{bit\_less}, and $n \le s_n$ by induction.  Then $s_w \in_h w$ gives
  $s_w < w \le s_w$, a contradiction.  \isn{hf\_not\_wmodel} follows: every
  instance of \isn{gz\_wmodel} has a \isn{zm\_inf} part
  (\isn{gz\_wmodel\_parts}).
\item \emph{Consistency without infinity} (\isn{gzf\_fin\_consistent}).  It is
  \isn{gzf\_eval.gzf\_sound\_fin} at the Ackermann structure: HOL's inductive
  evaluation over it, at an arbitrary interpretation of $\somega$, which does not
  occur in the statement.  \isn{gzf\_sound\_fin} is \isn{gzf\_ent\_gzJW\_fin\_w}
  (\cref{sec:app-sets:soundness}) through \isn{gz\_wmodel\_core\_of} (step 1 of
  \cref{sec:app-sets:ladder} without infinity), with \isn{gzJW\_consistent}.  The
  named systems \isn{gzf\_base\_fin}, \isn{gzf\_full\_fin} and their extension by
  \PRecS are instances.
\item \emph{The coded calculus without infinity} (\isn{zf\_fin\_wf\_consistent}).
  The translation without infinity: in \isn{gzfW\_fin}, \isn{gz\_zf\_embed\_fin}
  is \isn{gz\_zder\_embed} of \cref{sec:app-sets:transl} at $A_x = \lambda c.\,c \ne
  \isn{gzaInf}$, with NEG by \isn{gz\_dec\_tr} and the axiom case by
  \isn{gz\_case\_ax\_fin}, the eight axiom lemmas other than infinity; with
  \isn{gz\_J\_contra} it gives \isn{gz\_zf\_consistency\_transfer\_fin}, and at
  \gbasefin, where \isn{gzf\_gzfW\_fin} applies because $\PSati \in
  \gbasefin$, the concrete \isn{gzf\_zf\_consistency\_transfer\_fin}.  A list as in
  the theorem would give $\vdash_{\gbasefin} 0 = 1$, against
  \isn{gzf\_base\_fin\_consistent}.
\end{enumerate}
The hypothesis-free result goes through soundness and the translation; it is
not obtained by showing that the hereditarily finite structure satisfies the
coded axioms.  By reading the proofs, no soundness theorem of \rga\ enters:
the semantic side is HOL's inductive evaluation over the Ackermann structure,
with that evaluation's determinacy and substitution lemmas, \rga's rules come
from the abstract locale \isn{sig\_model} at that evaluation
(\isn{gz\_sig\_model}), and \isn{gzJW\_consistent} is proved directly.
This is a reading of the proofs; the dependency check of the session
(\isn{HFM\_Check}) tests only that the infinity laws and the facts of the
full model stay out.

\subsection{Satisfaction}
\label{sec:app-sets:sat}

\subsubsection{The satisfaction term}
\label{sec:app-sets:satdef}

The environment layer (\isn{GZF\_Sat}) is built in locales over the set
interface; at the set calculus it is the Kuratowski instance \isn{kur\_fo},
interpreted at every tag set in the locale \isn{sat\_gzf} (\isn{SAT\_KurGZF}).
An environment is a set; extending $e$ by a set $x$ is the Kuratowski pair
$\isn{kur\_P}\;x\;e = \spair{\spair x x}{\spair x e}$, and the $i$-th lookup is
$\isn{prj}\;i\;e$, a fixed-point expression that drops $i$ entries and reads the
head (\isn{SAT\_Env}).  The laws used below hold at every tag set:
$\isn{kur\_P}\;x\;e$ is a set (\isn{fe\_Ep\_S}); at a numeral $\bar 0$ the lookup
of $\isn{kur\_P}\;x\;e$ equals $x$ (\isn{fe\_prj0\_Ep}); at $\suc\bar j$ it equals
the lookup at $\bar j$ in $e$ (\isn{fe\_prj\_num\_Ep}).  At an open index $i$
with $i\,\jnat$, the lookup is a set (\isn{fe\_prj\_S'}), whose proof uses number
induction at a set body, hence \PNind (\isn{kur\_fo\_rec}).

Formula codes are numbers built in \rga by code builders: $\isn{zsx\_mkIn}$ and
$\isn{mkEqS}$ of two variable codes $\isn{zsx\_vc}\,\bar i$, $\isn{mkNegS}$,
$\isn{mkOrS}$ and $\isn{zsx\_mkAll}$.  Four guards $\isn{zsx\_gAt}$,
$\isn{zsx\_gNeg}$, $\isn{zsx\_gOr}$, $\isn{zsx\_gAll}$ recognize a code's shape by
rebuilding it from its kids $\isn{zsx\_k1}$, $\isn{zsx\_k2}$ and comparing; they are
\rga\ terms decided at every number (\isn{SAT\_Codes}).  The satisfaction term is
$\Sat(c, e) = \isn{zsx\_Sat}\;c\;e = G\cdot c\cdot e$ with $G =
\isn{trmGfix}\,(\lambda\,\mathit{body})$, a two-place fixed point whose body at $c$
and $e$ is the disjunction of four guarded clauses (\isn{zsx\_cl}):
\begin{align*}
  & (\mathit{gAt}(c) \wedge \mathit{At}(c,e)) \;\lor\;
  (\mathit{gNeg}(c) \wedge \neg\Sat(k_1 c, e)) \\ {}\lor{}&
  (\mathit{gOr}(c) \wedge (\Sat(k_1 c, e) \lor \Sat(k_2 c, e))) \;\lor\;
  (\mathit{gAll}(c) \wedge \sall x.\,\Sat(k_1 c, \isn{kur\_P}\;x\;e)),
\end{align*}
where the atom clause $\mathit{At}(c,e)$ (\isn{zsx\_At}) is itself a guarded
choice between membership and equality of the lookups at the two variable
indices of $c$.  \isn{zsx\_unf} unfolds the fixed point in four forms: $\Gamma
\vdash \mathit{cl}(c,e)$ and $\Gamma \vdash \Sat(c,e)$ are interderivable, and so
are their negations; this is one head step of the fixed-point combinator in
each direction (\isn{sat\_gfix2\_red}).

\paragraph{Four-polarity equivalence.}
The calculus is not bivalent, so an equivalence between $s$ and $t$ at a context
is stated for both polarities:
\[
  \isn{zsx\_bic}\;\Gamma\;s\;t \iff (\Gamma \vdash s \Rightarrow \Gamma \vdash t)
  \wedge (\Gamma \vdash t \Rightarrow \Gamma \vdash s) \wedge (\Gamma \vdash \neg s
  \Rightarrow \Gamma \vdash \neg t) \wedge (\Gamma \vdash \neg t \Rightarrow \Gamma \vdash
  \neg s),
\]
four implications between HOL statements of derivability (\isn{SAT\_ZF}).  It is
transitive (\isn{zsx\_bic\_trans}), commutes with negation
(\isn{zsx\_bic\_neg}: the double negations are \rga's \isn{ir\_dnegI} and
\isn{ir\_dnegE}) and with disjunction when the two components hold at every
superset of the context (\isn{zsx\_bic\_or}: the positive direction eliminates the
disjunction, and each branch adds a hypothesis).

\paragraph{The inversions} (\isn{SAT\_Inv}).  At a code built from open kids,
the guards evaluate by \rga\ derivations at open arguments, carried into the
calculus by \isn{sat\_via1} and \isn{sat\_via2}; the clause selection then reads the
satisfaction of the built code.  Each inversion is a family of four rules.  For
the quantifier, \isn{zsx\_inv\_All}, at $d\,\jnat$:
\begin{enumerate}
\item from $\Gamma \vdash \Sat(\isn{zsx\_mkAll}\;d, e)$ and $\Gamma \vdash x\jS$,
  $\Gamma \vdash \Sat(d, \isn{kur\_P}\;x\;e)$;
\item if $\Delta \vdash \Sat(d, \isn{kur\_P}\;x\;e)$ at every extension $\Delta$ and every
  $x$ with $\Delta \vdash x\jS$, then $\Gamma \vdash \Sat(\isn{zsx\_mkAll}\;d, e)$;
\item from $\Gamma \vdash \neg\Sat(\isn{zsx\_mkAll}\;d, e)$, every $q$ that follows
  at every extension from a set $x$ with $\neg\Sat(d, \isn{kur\_P}\;x\;e)$ is
  derivable at $\Gamma$;
\item from $\Gamma \vdash \neg\Sat(d, \isn{kur\_P}\;x\;e)$ and $\Gamma \vdash x\jS$,
  $\Gamma \vdash \neg\Sat(\isn{zsx\_mkAll}\;d, e)$.
\end{enumerate}
\isn{zsx\_inv\_Neg}, \isn{zsx\_inv\_Or}, \isn{zsx\_inv\_In} and \isn{zsx\_inv\_Eq}
are the analogs for the other shapes.

\subsubsection{The Tarski equivalences}
\label{sec:app-sets:tarski}

\begin{thm}[The satisfaction term agrees with the translation; classical]
At every tag set: for every well-formed formula $\varphi$ with its free variables
below the length of a list $ts$, every well-formed $\Gamma$ and every $e$ with
$\Gamma \vdash e\jS$ and $\Gamma \vdash \isn{prj}\;\bar i\;e \seq t_i$ for every $i <
|ts|$,
\[
  \isn{zsx\_bic}\;\Gamma\;(\Sat(\bar{\ulcorner\varphi\urcorner}, e))\;(\trz(\varphi)[ts]).
\]
\isastmt{sat-tarski}
\thmnames{\isn{sat\_gzf.sat\_tarski}}{}
\end{thm}

This is \cref{thm:adopt-tarski}.  It is \isn{kur\_fo.zsx\_tarski} at the
instance \isn{sgk} of \isn{sat\_gzf}; $\bar{\ulcorner\varphi\urcorner}$ is the
numeral of the code of $\varphi$.  The theorem is a schema of derived rules
stated in HOL, four implications per formula; no object-level biconditional is
derived.

\paragraph{Proof.}
Induction on the well-formed formula $\varphi$ (\isn{gzwf\_induct}: membership and
equality atoms between variables, negation, disjunction, the quantifier),
generalizing $\Gamma$, $e$ and $ts$.  Motive: \emph{for all $\Gamma, e, ts$: if
$\varphi$ is fresh above $|ts|$, $\Gamma$ is well formed, $\Gamma \vdash e\jS$ and
$\Gamma \vdash \isn{prj}\;\bar i\;e \seq t_i$ for every $i < |ts|$, then
$\isn{zsx\_bic}\;\Gamma\;(\Sat(\bar{\ulcorner\varphi\urcorner}, e))\;(\trz(\varphi)[ts])$.}
\begin{enumerate}
\item \emph{Atoms} ($v_p \in v_q$, $v_p = v_q$; \isn{zsx\_atom\_case}).  The
  numeral $\bar{\ulcorner v_p \in v_q\urcorner}$ equals the built code $c =
  \isn{zsx\_mkIn}\;(\isn{zsx\_vc}\;\bar p)\;(\isn{zsx\_vc}\;\bar q)$
  (\isn{zsx\_num\_In}, an \rga\ derivation moved in by \isn{g\_via0}), and
  \isn{zsx\_Sat\_cong\_bic} moves satisfaction along the equation.  The
  inversion \isn{zsx\_inv\_In} reads $\Sat(c,e)$ as $\mathit{At}(c, e)$; the atom
  clause's guards (membership guard derivable, equality guard refuted) select
  $\isn{prj}\;i_c\;e \smem \isn{prj}\;j_c\;e$ (\isn{zsx\_sel2\_1}); the index
  readers give $i_c = \bar p$ and $j_c = \bar q$; and the hypotheses on the
  lookups replace them by $t_p$ and $t_q$ (\isn{zsx\_tr4\_bic}).  Each link is a
  four-polarity equivalence, and \isn{zsx\_bic\_trans} chains them.  Equality is
  the same with \isn{zsx\_inv\_Eq} and \isn{zsx\_sel2\_2}.
\item \emph{Negation.}  The induction hypothesis at the same $\Gamma, e, ts$, the
  code equation \isn{zsx\_num\_Neg}, the inversion \isn{zsx\_inv\_Neg} (its four
  rules, with \isn{ir\_dnegI} and \isn{ir\_dnegE} for the negated polarities) and
  \isn{zsx\_bic\_neg}.
\item \emph{Disjunction.}  The induction hypotheses for both disjuncts, taken at
  every well-formed superset $\Delta$ of $\Gamma$ (the hypotheses on $e$ and the
  lookups are weakened, \isn{ir\_weaken\_sub}), the code equation, the inversion
  \isn{zsx\_inv\_Or} (whose negated polarity uses \isn{ir\_disjI3} and the two
  eliminations \isn{ir\_disjE2}, \isn{ir\_disjE3}) and \isn{zsx\_bic\_or}.
\item \emph{The quantifier} $\forall b$ (worked).  The target is $\trz(\forall
  b)[ts] = \sall\,\lambda.\,T$ with $T = \trz(b)[ts]^{\uparrow}$, and
  $T[x] = \trz(b)[x :: ts]$ (\isn{gzms\_bsub}).  Let $d =
  \bar{\ulcorner b\urcorner}$; the code of $\forall b$ equals $\isn{zsx\_mkAll}\;d$
  (\isn{zsx\_num\_All}).  \emph{The induction hypothesis at an extension}
  (\texttt{IHx}): at every extension $\Delta$ of $\Gamma$ and every $x$ with
  $\Delta \vdash x\jS$,
  \[
    \isn{zsx\_bic}\;\Delta\;(\Sat(d, \isn{kur\_P}\;x\;e))\;(T[x]),
  \]
  by the induction hypothesis at $\Delta$, $\isn{kur\_P}\;x\;e$ and $x :: ts$: the
  environment is a set (\isn{fe\_Ep\_S}), its lookup at $\bar 0$ is $x$
  (\isn{fe\_prj0\_Ep}), and at $\suc\bar j$ it is the lookup at $\bar j$ in $e$
  (\isn{fe\_prj\_num\_Ep}), equal to $t_j$ by the hypothesis moved to $\Delta$
  (\isn{fd\_eq\_trans}).  The four polarities:
  \begin{itemize}
  \item[(a)] $\Gamma \vdash \Sat(\isn{zsx\_mkAll}\;d, e) \Rightarrow \Gamma \vdash
    \sall\,\lambda.\,T$.  By \isn{fd\_wpI\_all} (the eigenvariable rule at
    extensions) it suffices to derive $T[x]$ at an extension $\Delta$ and a set
    $x$: inversion (1) at $\Delta$ gives $\Sat(d, \isn{kur\_P}\;x\;e)$, and the
    first implication of \texttt{IHx} gives $T[x]$.
  \item[(b)] $\Gamma \vdash \sall\,\lambda.\,T \Rightarrow \Gamma \vdash
    \Sat(\isn{zsx\_mkAll}\;d, e)$.  By inversion (2) it suffices to derive
    $\Sat(d, \isn{kur\_P}\;x\;e)$ at an extension $\Delta$ and a set $x$: the
    quantifier's elimination at $x$ (\isn{fd\_allE\_beta}) gives $T[x]$, and the
    second implication of \texttt{IHx} gives the satisfaction.
  \item[(c)] $\Gamma \vdash \neg\Sat(\isn{zsx\_mkAll}\;d, e) \Rightarrow \Gamma \vdash
    \neg\sall\,\lambda.\,T$.  Inversion (3) with $q = \neg\sall\,\lambda.\,T$: at an
    extension $\Delta$ with a set $x$ and $\neg\Sat(d, \isn{kur\_P}\;x\;e)$, the
    third implication of \texttt{IHx} gives $\neg T[x]$, and the negated
    quantifier's introduction at $x$ (\isn{fd\_not\_allI\_beta}) gives
    $\neg\sall\,\lambda.\,T$.
  \item[(d)] $\Gamma \vdash \neg\sall\,\lambda.\,T \Rightarrow \Gamma \vdash
    \neg\Sat(\isn{zsx\_mkAll}\;d, e)$.  The negated quantifier's elimination at
    extensions (\isn{fd\_wp\_not\_allE}) reduces the claim to an extension
    $\Delta$ with a set $x$ and $\neg T[x]$; the fourth implication of \texttt{IHx}
    gives $\neg\Sat(d, \isn{kur\_P}\;x\;e)$, and inversion (4) gives the negated
    satisfaction of the quantifier code.
  \end{itemize}
  \isn{zsx\_bic\_trans} with the code equation finishes the case.
\end{enumerate}
No rule with a tag is used: the lookups are at numerals, the quantifier rules are
the core's, and the inversions use only the core and the untagged packages
behind \isn{kur\_fo} (extensionality, the empty set, pairing, union, separation,
replacement, the bounded rule and conversion, \isn{sat\_gzf\_kur\_fo}).

\subsubsection{Totality}
\label{sec:app-sets:tot}

\begin{thm}[Satisfaction is decided; classical, a derived rule; at variables $c$, $e$ under the hypotheses $c\,\jnat$ and $e\jS$, a derivation in \gzf at every tag set containing \PSati and \PNind]
At every tag set with \PSati and \PNind, every well-formed $\Gamma$ with $\Gamma
\vdash c\,\jnat$ for a well-formed $c$ and $\Gamma \vdash e\jS$ derives
$\dec{\Sat(c, e)}$.  The statement below is stated in the locale
\isn{sat\_gzf\_tot}, whose assumptions are these two tags, and holds
under them; it is printed in locale form.
\isastmtLoc{sat-TOT+1}
\thmnames{\isn{sat\_gzf\_tot.sat\_TOT}}{}
\end{thm}

This is \cref{thm:adopt-tot}.  It is the generic \isn{fo\_struct\_nind.zsx\_TOT}
(\isn{SAT\_Tot}) at the instance \isn{kur\_fo\_nind}, which the tags \PSati and \PNind
provide (\isn{sat\_gzf\_kur\_fo\_nind}).  The locale \isn{fo\_struct\_nind} adds to the
satisfaction layer number induction at every body, set-level totality in the
shape \isn{Q\_dec} ($\sall$ of decidedness gives decidedness of $\sall$), and the
decidedness of the atom clause at every code and every set (\isn{At\_dec}).  At
the Kuratowski instance \isn{Q\_dec} is \isn{gs\_sati}, and \isn{At\_dec} is
\isn{zsx\_At\_dec}: the guards are decided, and the two lookups at the open
indices $i_c$, $j_c$ are sets (\isn{fe\_prj\_S'}, which uses \PNind), so membership
and equality between them are decided by the core.

\paragraph{Proof.}
\begin{enumerate}
\item \emph{The step} (\isn{zsx\_tot\_step}).  If $\Delta \vdash \dec{\Sat(d,
  e')}$ at every extension $\Delta$, every well-formed $d$ with $\Delta \vdash d\,\jnat$
  and $\Delta \vdash \suc d \le c$, and every set $e'$, then $\Gamma \vdash
  \dec{\Sat(c, e)}$.  Clause by clause, each clause's guard is decided
  (\isn{zsx\_gdec}) and the clause is a conjunction of the guard with a decided
  part (\isn{fd\_and\_TB}): the atom by \isn{At\_dec}; negation and disjunction by
  the hypothesis at the kids, which lie below $c$ under the clause's guard
  (\isn{zsx\_lt\_Neg}, \isn{zsx\_lt\_Or1}, \isn{zsx\_lt\_Or2}, \rga\ derivations at
  open codes), and \isn{ir\_negTI}, \isn{ir\_orTI}; the quantifier by
  \isn{fd\_wpI\_all} at the body $(\ldots)\,\jbool$, where at an extension and a
  set $x$ the hypothesis at $k_1 c$ and the set $\isn{kur\_P}\;x\;e$ decides
  $\Sat(k_1 c, \isn{kur\_P}\;x\;e)$, \isn{zsx\_conv\_TB} moves this across the
  $\beta$-step, and \isn{Q\_dec} decides the universal.  The disjunction of the
  four decided clauses is decided, and \isn{zsx\_Sat\_B\_of\_cl} folds the fixed
  point.
\item \emph{The motive} (\isn{zsx\_Mt}).  $\mathit{Mt}(n) = \mathbf A\cdot
  \lambda j.\,(j \le n) \limp \sall\,e.\,\dec{\Sat(j, e)}$, with $j \le n$ written
  as $j \mathbin{\dot-} n = 0$: \emph{every code up to $n$ is decided at every
  set}.  It mentions sets, so its induction uses \PNind.  \isn{zsx\_Mt\_E} reads it
  at a $d \le n$ and a set $e$ (\isn{ir\_univE}, \isn{ir\_mp}, \isn{fd\_allE\_beta});
  \isn{zsx\_Mt\_I} introduces it from the decidedness of every code $\le n$ at
  every extension (\isn{rp\_allI} at a fresh index, \isn{ir\_impI\_bool} at the
  decided bound, \isn{fd\_wpI\_all}).
\item \emph{The induction} (\isn{zsx\_TOT}).  Choose $i$ fresh for $\Gamma$.
  Base, $\mathit{Mt}(0)$: by \isn{zsx\_Mt\_I} and the step at a $j \le 0$, whose
  hypothesis is vacuous: a $d$ with $\suc d \le j \le 0$ gives both $\suc d \le 0$
  and its refutation (\isn{zsx\_lt0W}), hence anything by explosion.  Step,
  $i\,\jnat, \mathit{Mt}(i), \Gamma \vdash \mathit{Mt}(\suc i)$: by \isn{zsx\_Mt\_I} and
  the step at a $j \le \suc i$; a kid $d$ with $\suc d \le j$ has $d \le i$
  (\isn{zsx\_lt\_predW}), so $\mathit{Mt}(i)$ decides it (\isn{zsx\_Mt\_E}).  Number
  induction at every body (\isn{ir\_nat\_ind\_sig}) at $c$ gives $\Gamma \vdash
  \mathit{Mt}(c)$, and \isn{zsx\_Mt\_E} at $d = c$ (since $c \mathbin{\dot-} c = 0$,
  \isn{gapSub\_self\_free}) gives $\Gamma \vdash \dec{\Sat(c, e)}$.
\end{enumerate}
The motive $\mathit{Mt}(n)$ quantifies over every code $\le n$, so it is
itself a bounded course-of-values motive: a kid of a code $\le \suc n$ is
$\le n$, and one number induction (\isn{ir\_nat\_ind\_sig}) on
$\mathit{Mt}$ does the work of a separate course-of-values wrapper.  The induction runs over all numbers, so the theorem holds at
every number $c$, codes of ill-formed or open formulas included.

\subsubsection{The Tarski clauses as sentences}
\label{sec:app-sets:clauses}

\begin{thm}[The clause of the universal quantifier; a derivation in \gzf at every tag set containing \PSati and \PNind]
At every tag set with \PSati and \PNind, the set calculus derives from
no hypotheses the closed sentence
\[
  \mathbf A\cdot\lambda d.\;\sall\,e.\;\bigl(\Sat(\isn{zsx\_mkAll}\;d, e)
  \leftrightarrow \sall\,x.\,\Sat(d, \isn{kur\_P}\;x\;e)\bigr),
\]
where $a \leftrightarrow b$ is $\isn{satx\_iff}\;a\;b = (a \limp b)
\land (b \limp a)$.
\isastmtLoc{zsx-ax-All-at+1}
\isastmt{satx-axAll-def}
\thmnames{\isn{zsx\_ax\_All}; \isn{sat\_gzf\_tot.zsx\_ax\_All\_at}}{}
\end{thm}

This is the quantifier clause of \cref{thm:adopt-clauses}; the other
four clauses have the same proof with their own inversion, and the
conjunction \isn{satx\_axTarski} is five conjunction introductions.
The sentence is defined in the locale of the satisfaction layer
(\isn{fo\_struct}: \isn{Qf} is the quantifier over environments, at
the set calculus $\sall$; \isn{Ep} is the update, at the set calculus
$\isn{kur\_P}$) and proved in the locale with totality
(\isn{fo\_struct\_nind}; the atomic clauses in the Kuratowski instance
\isn{kur\_fo\_nind}).  The closed form \isn{zsx\_ax\_All} is the
instance at the set calculus, where the two tags give that locale
(\cref{sec:app-sets:tot}).

\paragraph{Proof.}
\begin{enumerate}
\item \emph{The body at open arguments} (\isn{satx\_All\_body}).  Let
  $\Delta$ be a context with $\Delta \vdash d\,\jnat$ for a well-formed
  $d$ and $\Delta \vdash x \jS$; write $c = \isn{zsx\_mkAll}\;d$ and
  $B(y) = \Sat(d, \isn{kur\_P}\;y\;x)$.  The claim is $\Delta \vdash
  \Sat(c, x) \leftrightarrow \sall\,y.\,B(y)$.  Both sides are
  decided: the left by totality (\cref{thm:adopt-tot}, \isn{zsx\_TOT},
  at the number $c$ and the set $x$), and the right by set-level
  totality in the shape \isn{Q\_dec}, from the decidedness of $B(y)$
  at every extension and every set $y$, which is totality again at
  $d$ and the set $\isn{kur\_P}\;y\;x$.  So each implication may be
  introduced by the restricted deduction rule (\isn{satx\_iffI}, two
  uses of \isn{ir\_impI\_bool}).
  \begin{itemize}
  \item \emph{Left to right.}  Under the hypothesis $\Sat(c, x)$,
    introduce the set quantifier at extensions (\isn{fd\_wpI\_all}):
    at an extension $\Delta'$ and a set $y$, inversion (1) of
    \isn{zsx\_inv\_All} (\cref{sec:app-sets:satdef}) gives $B(y)$.
  \item \emph{Right to left.}  Under the hypothesis $\sall\,y.\,B(y)$,
    inversion (2) asks for $B(y)$ at every extension and every set
    $y$, which the quantifier's elimination supplies
    (\isn{fd\_allE\_beta}).
  \end{itemize}
  The inversions use $d\,\jnat$, the well-formedness of the expression
  $d$ and of $x$, and nothing else: they do not ask that $d$ be the
  code of a formula, because the code builder produces a number whose
  guard and whose kid are derivable at every number $d$.
\item \emph{The sentence} (\isn{satx\_All\_J}).  At any well-formed
  context $\Gamma$: introduce \rga's universal at a variable $v_j$
  fresh for $\Gamma$, with the hypothesis $v_j\,\jnat$
  (\isn{rp\_allI}); push the substitution of $v_j$ through the body;
  introduce the set quantifier at extensions (\isn{fd\_wpI\_all}) with
  a set $x$; and apply step 1 at $d = v_j$.  The number variable is
  introduced as a variable and not as an arbitrary expression because
  the inversions need the well-formedness of $d$, which a variable
  has.  The match of the unfolded definition against step 1 is
  syntactic: the instance of the body is the equation $\isn{bsub}\;y\;
  B = \Sat(d, \isn{kur\_P}\;y\;x)$, so the de Bruijn indices of the
  sentence, the update's argument order among them, are those of the
  satisfaction term's own quantifier clause.
\item \emph{At the set calculus} (\isn{satx\_All\_0}, \isn{zsx\_ax\_All}).
  Step 2 at the empty context, in the instance of the locale that
  \PSati and \PNind provide.
\end{enumerate}
The negation and disjunction clauses (\isn{satx\_Neg\_J},
\isn{satx\_Or\_J}) replace the inversion by \isn{zsx\_inv\_Neg} and
\isn{zsx\_inv\_Or}; their right sides are decided by totality at the
kids, with no further use of set-level totality.  The atomic clauses
(\isn{satx\_In\_0}, \isn{satx\_Eq\_0}) chain the inversion of the atom,
the selection of the atom clause's membership or equality arm, and the
transport along the index readers, as in case 1 of the Tarski
equivalences (\cref{sec:app-sets:tarski}); their right sides are
decided by the core, since the projections of a set at number indices
are sets (\isn{fe\_prj\_S'}).  In all five, set-level totality enters
through totality, which decides the left side; the test theory
\isn{SATX\_Check} checks that the rules of the two tags lie under every
clause, and that the rules of the infinity package, of
$\in$-induction at every body and of set-valued recursion do not.  A
further lemma reads a clause back at instances
(\isn{satx\_read\_Neg}: from the negation sentence, a number $d$, a set
$e$ and $\Sat(\isn{mkNegS}\;d, e)$, the calculus derives $\neg\Sat(d,
e)$), so the sentences carry the content of the inversions.

\subsection{The consistency sentence and its exactness (structured sketch)}
\label{sec:app-sets:con}

\begin{thm}[The set calculus derives the consistency sentence of the \zfc\ checker; a derivation in \gzf at every tag set containing \PSati, \PNind and \PInf]
At every tag set containing \PSati, \PNind and \PInf, the set calculus derives the
consistency sentence $\ConS$ of the node-guarded \zfc\ checker at the code of
$\neg(v_0 = v_0)$, from no hypotheses.
\isastmt{cz-tblZFCS-ConE-at}
\thmnames{\isn{cz\_tblZFCS\_ConE\_at}}{}
\end{thm}

This is \cref{thm:adopt-con}.  The derivation is a derivation in the set calculus
with the tags \PSati, \PNind and \PInf.  Its dependencies contain no fact
whose name marks it as a soundness theorem or a fact about a model of the set
calculus (the dependency check \isn{CX\_Check2} tests this), so it uses no
model hypothesis.  The same check excludes by name the three facts about
truth in \rga's omega model that the truth reading uses
(\cref{sec:adopt:head}); that the derivation uses no other fact of that
kind holds by reading the proofs.

\paragraph{The vocabulary.}
The generic checker of the G\"odel paper~\cite{goedel-paper} is transcribed there
in the appendix ``The generic checker's and \iga's tables''; this paragraph names
only what the proof uses.  A table is a list of primitive recursive indices
(rows); $\isn{drvChkIdxG}\;L = \isn{orNestIdx}\;L$ is their disjunction.  At a table
$\mathcal D$, $\isn{iTreeValidD}\;\mathcal D\;m$ says that $m$ codes a list every
position of which fires $\mathcal D$, and $\isn{iChkD}\;\mathcal D\;p\;c$ says that
$p$ is nonzero and valid, its root judgment has no hypotheses, and its conclusion
is $c$.  $\isn{ConOf}\;\mathit{Chk}\;\mathit{bad} = \mathbf A\cdot\lambda p.\,\neg
\mathit{Chk}(p, \mathit{bad})$.  The node-guarded table $\isn{cz\_tblZFCS}$
(\isn{CX\_Strict}) is the map of $\isn{cz\_sgIdx}\;E = \isn{andIdx}\;E\;\isn{cz\_ngIdx}$
(the node guard: every hypothesis is a formula code, the conclusion a formula code
or a variable payload) over the 26 rows: the seventeen logical rows
$\isn{cz\_tbl17X}$, the six closed-axiom rows $\isn{cz\_axIdx}\;\varphi$ (the
conclusion equals the numeral of the code of $\varphi$), the guarded schema rows
$\isn{cz\_axSepSIdx}$ and $\isn{cz\_axRepSIdx}$, and the choice row.  The absurdity
code is $\isn{cz\_badE} = \isn{mkNegS}\,(\isn{mkEqS}\,(\isn{zsx\_vc}\,\bar
0)\,(\isn{zsx\_vc}\,\bar 0))$, which \rga\ proves equal to the numeral of
$\ulcorner\neg(v_0 = v_0)\urcorner$ (\isn{cz\_badE\_num}).  The \emph{node truth}
(\isn{cz\_NT}, \isn{CZ\_Toy}) of a judgment code $j = \langle H, c\rangle$ is
\[
  \mathit{NT}\cdot j \;=\; \sall\,e.\;\isn{cz\_SatL}(H, e) \limp \Sat(c, e):
\]
at every environment, if every hypothesis code of the list $H$ is satisfied, so is
the conclusion.  \isn{cz\_NT\_I} introduces it at extensions (with
\isn{ir\_impI\_bool} at the antecedent, decided by totality, \isn{cz\_SatL\_dec}),
\isn{cz\_NT\_E} eliminates it.  An \emph{arm} of a row $E$ for the node truth
$\mathit{NT}$ (\isn{gfold\_snd}, \isn{CZ\_Fold}) is the derived rule: at every
extension $\Delta$ and every well-formed $k$ with $\Delta \vdash k\,\jnat$, if $E$
fires at the node $k$, every node of the tail of $k$ is node-true
($\isn{ndAllT}\;\mathit{NT}\;(\isn{cpSnd}\;k)$), and the list from $k$ is valid,
then $\Delta \vdash \mathit{NT}\cdot(\isn{cpFst}\;k)$: the head judgment is node-true.

\paragraph{Proof.}
\begin{enumerate}
\item \emph{Assembly} (\isn{cz\_tblZFCS\_ConE\_at}).  The tags give the locale
  \isn{cz\_zfa\_inf} at $\vdash_{\mathit{gp}}$ (\isn{cz\_gzf\_zfa\_inf}): the Kuratowski
  structure with totality (\isn{kur\_fo\_nind}, from \PNind and \PSati), the bundle
  \isn{gzfW\_fin}, and the infinity package.  There \isn{cz\_tblZFCS\_ConE} is
  \isn{cz\_tbl\_ConE} with the arms of every row of the table.
\item \emph{From arms and a root step to the sentence} (\isn{cz\_tbl\_ConE},
  \isn{CZ\_BadE}; \isn{cz\_tbl\_ConG}, \isn{CZ\_Tbl10}).  This is the generic
  \isn{gfold\_con} at $\mathit{NT} = \isn{cz\_NT}$, $\mathit{bad} = \isn{cz\_badE}$
  and the empty context, with the root step \isn{cz\_rootE} (step 4).
\item \emph{The fold} (\isn{gfold\_con}, in the locale \isn{gfold\_calc}: \rga's
  rules over a signature with $\beta$-steps and number induction at every body).
  Hypotheses: an arm for every row, a closed numeral-valued $\mathit{bad}$, and the
  root step: at every extension and every number $j$ with no hypotheses
  ($\isn{iMcLen}\;(\isn{cpFst}\;j) = 0$), conclusion $\mathit{bad}$ and
  $\mathit{NT}\cdot j$, the extension derives $\suc 0 = 0$.
  \begin{enumerate}
  \item \emph{The arm of the table} (\isn{gfold\_nest\_snd}): by induction on the
    list of rows, the disjunction of rows has an arm when every row does; the
    empty disjunction never fires (\isn{fc\_nest\_nil} gives $\suc 0 = 0$), and a
    nonempty one splits (\isn{fc\_nest\_split}) into a disjunction eliminated by
    \isn{ir\_disjE1}.
  \item \emph{The universal fold} (\isn{gfold\_fold}): $\vdash \mathbf A \cdot
    \isn{ndFoldM}\;\mathcal D\;\mathit{NT}$, where $\isn{ndFoldM}\;\mathcal
    D\;\mathit{NT}\cdot x$ is $\isn{iTreeValidD}\;\mathcal D\;x \limp
    \isn{ndAllT}\;\mathit{NT}\;x$: every valid list has only node-true nodes.
    \rga's universal introduction reduces it to $v_0\,\jnat \vdash
    \isn{ndFoldM}\;\mathcal D\;\mathit{NT}\cdot v_0$.
  \item \emph{Course of values} (\isn{gfold\_cov}).  The accumulator is
    $\isn{gfold\_acc}\;m\;x = \mathbf A\cdot\lambda y.\,(y < x) \limp m\cdot y$, with
    $m = \isn{ndFoldM}\;\mathcal D\;\mathit{NT}$: \emph{$m$ holds below $x$}.  One
    number induction (\isn{ir\_nat\_ind\_sig}) at a fresh index $i$, with motive
    $\isn{gfold\_acc}\;m\;v_i$: the base by \isn{gfold\_acc\_0}, the step by
    \isn{gfold\_acc\_S} from $m \cdot v_i$, which the course-of-values premise
    gives from the accumulator at $v_i$.  The motive mentions $\mathit{NT}$, hence
    $\Sat$ and sets, so this induction is number induction at a body outside
    \rga's syntax: the use of \PNind.
  \item \emph{The fold step} (\isn{gfold\_step}).  At $x$ with the accumulator,
    derive $\isn{iTreeValidD}\;\mathcal D\;x \limp \isn{ndAllT}\;\mathit{NT}\;x$ by
    \isn{ir\_impI\_bool}; the antecedent is an \rga\ formula decided in \rga
    (\isn{fc\_acc\_B}).  Under it, $x = 0$ or $x = \suc k$ (\isn{ir\_zero\_or\_sucR}).
    At $0$ the list is empty (\isn{gfold\_all\_nil}).  At $\suc k$, the \rga\ lemma
    \isn{gfold\_split} gives: $k$ is a number, the table fires at $k$, the tail
    $\isn{cpSnd}\;k$ is valid and below $x$, the list from $k$ is valid, and $x$ is
    the cons of the head and the tail.  The accumulator at the tail gives
    $\isn{ndAllT}$ of the tail (\isn{gfold\_acc\_E}, \isn{ir\_mp}); the arm of the
    table gives $\mathit{NT}$ at the head; \isn{gfold\_all\_cons} joins them.  The
    arithmetic facts are \rga\ lemmas moved in by \isn{sat\_via1},
    \isn{sat\_via2} and \isn{gfold\_via3}; every fact that mentions $\mathit{NT}$
    is proved from the abstract rules.
  \item \emph{The sentence.}  By \isn{gfold\_wpI\_all}, fix an extension $\Theta$
    and a number $p$, and derive $\neg\isn{iChkD}\;\mathcal D\;p\;\mathit{bad}$.  The
    checker atom is decided (\isn{gfold\_hq\_iChkD}).  On the negative side the
    hypothesis rule closes.  On the positive side, the \rga\ lemma
    \isn{gfold\_root\_rga} reads the acceptance: $p$ is valid, its root node is
    $j = \isn{cpFst}\,(\isn{trmPredR}\;p)$ at position 0, with no hypotheses and
    conclusion $\mathit{bad}$.  The universal fold at $p$ gives
    $\isn{ndAllT}\;\mathit{NT}\;p$, its instance at position 0 gives
    $\mathit{NT}\cdot j$ (\isn{gfold\_all\_E}, \isn{gfold\_tp}), and the root step
    gives $\suc 0 = 0$, hence $\neg\isn{iChkD}\;\ldots$ by explosion
    (\isn{gfold\_absurd}).
  \end{enumerate}
\item \emph{The root step} (\isn{cz\_rootE}, in \isn{kur\_fo\_nind}).  Given
  $\mathit{NT}\cdot j$ with no hypotheses and conclusion \isn{cz\_badE}: at the
  empty set as environment, the hypothesis list is satisfied
  (\isn{cz\_SatL\_len0}), so \isn{cz\_NT\_E} gives $\Sat(\isn{cpSnd}\;j, \semp)$, and
  the code equation gives $\Sat(\isn{cz\_badE}, \semp)$ (\isn{zsx\_Sat\_cong}).  The
  negation inversion \isn{zsx\_inv\_Neg} gives $\neg\Sat(d, \semp)$ for the code $d$
  of $v_0 = v_0$.  On the other side, \isn{cz\_Sat\_Eq} reads $\Sat(d, \semp)$ as the
  set equality of the lookup $\isn{prj}\;\bar 0\;\semp$ with itself, a set by
  \isn{fe\_prj\_S'}, and \isn{gs\_eq\_refl} derives it.  Explosion gives $\suc 0 =
  0$.
\item \emph{The arms} (\isn{cz\_tblZFX\_arms}, \isn{cz\_strict\_arms}).  The node
  guard is dropped inside the calculus: \isn{gfold\_snd\_and} (\isn{CX\_Guard}) gives
  the arm of $\isn{andIdx}\;E\;G$ from the arm of $E$, because firing of the
  conjunction gives firing of $E$ in \rga (\isn{ndFire\_andIdxD}).  The guard
  of the row of existential elimination, that its conclusion is a formula code,
  sits at the top of the row ($\isn{cz\_exESIdx} = \isn{andIdx}\;\isn{cz\_exEIdx}\;
  (\isn{zwfAt}\;\isn{ccOfIdx})$) and is dropped by \isn{gfold\_snd\_and} as well.
  The inner guards of the rows of renaming, equality substitution and the two
  schemas sit on a cited payload and are dropped the same way inside citation
  searches (\isn{gfold\_snd\_cite1c\_and} and its twins, from
  \isn{ndFire\_cite1c\_andD}).  So every arm of the node-guarded table comes from an
  arm of a row of the table without these guards
  (\cref{sec:app-sets:tab-arms}).  Two arms are worked here: the
  arm of a closed axiom and the arm of the hypothesis row.  The other
  arms are not worked; they are listed by name in
  \cref{sec:app-sets:tab-arms}.  Among them are the arms of universal
  introduction and of the
  separation and replacement schemas, at an arbitrary formula code.
  \begin{itemize}
  \item \emph{A closed axiom} (\isn{cz\_arm\_axC}, \isn{CZ\_AxClosed}; worked).  The
    row fires at $k$ when the conclusion $C$ of the head equals the numeral of
    $\ulcorner\varphi\urcorner$ (\isn{cz\_ax\_read}, an \rga\ derivation).  To show
    $\mathit{NT}$ at the head, by \isn{cz\_NT\_I} fix an extension $\Delta'$ and a set
    $e$ (the hypotheses are not used): the closed form of the Tarski equivalences
    (\isn{zsx\_tarski\_closed}) turns $\Delta' \vdash \trz(\varphi)$ into $\Delta' \vdash
    \Sat(\bar{\ulcorner\varphi\urcorner}, e)$, and the code equation moves it to
    $C$.  The premise $\Delta' \vdash \trz(\varphi)$ at every well-formed context is
    the translation's instance theorem: \isn{gs\_zf\_ext\_bati}, \isn{gz\_pair\_inst},
    \isn{gz\_union\_inst}, \isn{gz\_pow\_inst}, \isn{gz\_inf\_inst},
    \isn{gz\_found\_inst} and \isn{gz\_ac\_inst} of \cref{sec:app-sets:transl}, step
    6, giving \isn{cz\_arm\_axExt}, \ldots, \isn{cz\_arm\_axAC}.  So the consistency
    sentence and the translation share these lemmas, and not the translation
    theorem itself.
  \item \emph{The hypothesis row} (\isn{cz\_arm\_hyp}, \isn{CZ\_Toy}).  The row fires
    when the conclusion code is a member of the hypothesis list (\isn{cz\_hyp\_read});
    at an extension with a set $e$ satisfying the list, \isn{cz\_SatL\_mem} turns the
    membership test into a position below the length at which the list holds the
    conclusion code (\isn{cz\_mem\_pos}, \isn{gfold\_ball\_nE}), reads the
    satisfaction of that entry (\isn{cz\_SatL\_E}) and moves it along the code
    equation.
  \end{itemize}
\end{enumerate}

\begin{table}[ht]
\centering
\small
\begin{tabular}{@{}>{\raggedright\arraybackslash}p{0.30\linewidth}>{\raggedright\arraybackslash}p{0.62\linewidth}@{}}
\toprule
rows & arm \\
\midrule
hypothesis, payload & \isn{cz\_arm\_hyp}, \isn{cz\_arm\_pay} (a payload $\chi \lor \neg\chi$ is satisfied by totality at $\chi$, \isn{cz\_Sat\_lem}) \\
weakening, reductio, double-negation elimination, the disjunction rules & \isn{cz\_arm\_wk1}, \isn{cz\_arm\_negI}, \isn{cz\_arm\_dnegE}, \isn{cz\_arm\_disjI1}, \isn{cz\_arm\_disjI2}, \isn{cz\_arm\_disjE} (\isn{CZ\_PropArms}) \\
universal elimination and introduction & \isn{cz\_arm\_allE}, \isn{cz\_arm\_allI} (\isn{CZ\_AllE}, \isn{CZ\_AllI}) at the readings of their detectors \isn{cz\_allE\_reads\_idx}, \isn{cz\_allI\_reads\_idx} (\isn{CZ\_QRows}) \\
equality, renaming, existential introduction and elimination, equality substitution & \isn{cz\_arm\_eqRefl}, \isn{cz\_arm\_eqSym}, \isn{cz\_arm\_eqTrans}, \isn{cz\_arm\_ren}, \isn{cz\_arm\_exI}, \isn{cz\_arm\_exE}, \isn{cz\_arm\_eqSubs}, collected in \isn{cz\_tbl17\_arms}; the inner guards of renaming, existential elimination and equality substitution dropped by \isn{gfold\_snd\_cite2c\_and}, \isn{gfold\_snd\_and} and \isn{gfold\_snd\_cite3c\_and} (\isn{cz\_tbl17X\_arms}) \\
closed axioms & \isn{cz\_arm\_axExt}, \isn{cz\_arm\_axPair}, \isn{cz\_arm\_axUnion}, \isn{cz\_arm\_axPow}, \isn{cz\_arm\_axInf}, \isn{cz\_arm\_axFound}, \isn{cz\_arm\_axAC}, all from \isn{cz\_arm\_axC} \\
separation, replacement & \isn{cz\_arm\_axSepS}, \isn{cz\_arm\_axRepS} from \isn{cz\_arm\_axSep}, \isn{cz\_arm\_axRep} (\isn{CZ\_AxSep}, \isn{CZ\_AxRep}), at an arbitrary formula code \\
node guard on every row & \isn{gfold\_snd\_and} (\isn{cz\_strict\_arms}) \\
\bottomrule
\end{tabular}
\caption{The arms behind the node-guarded table $\isn{cz\_tblZFCS}$.  Only the closed-axiom
  arm and the hypothesis arm are worked in the text.}
\label{sec:app-sets:tab-arms}
\end{table}

\subsubsection{Exactness (outline)}
\label{sec:app-sets:exact}

\begin{thm}[The checker and its consistency sentence are exact; classical]
Every valid well-formed source proof list containing $c$ at the empty context gives
a number $L$ at which \rga\ derives the acceptance of $L$ with conclusion
$\ulcorner c\urcorner$ by the node-guarded checker.  At a well-formed formula $c$, \rga\
derives such an acceptance at some $L$ exactly when $c$ has a well-formed proof.  At
the absurdity code, with choice, acceptance at some $L$ holds exactly when the coded
\zfc\ calculus has a well-formed proof of $\neg(v_0 = v_0)$, and $\ConS$ is true in
\rga's omega model exactly when it has none.  For every table and every closed,
numeral-valued code $\mathit{bad}$, the sentence $\isn{ConOf}$ is true in the omega
model exactly when \rga\ derives the acceptance at no numeral.
\isastmt{cz-chkS-complete}
\isastmt{cz-tblS-accept-iff}
\isastmt{cz-tblZFCS-accept-iff}
\isastmt{cz-tblZFCS-true-iff}
\isastmt{cz-ConOf-true-iffG}
\thmnames{\isn{cz\_chkS\_complete}, \isn{cz\_tblS\_accept\_iff}, \isn{cz\_tblZFCS\_accept\_iff}, \isn{cz\_tblZFCS\_true\_iff}, \isn{cz\_ConOf\_true\_iffG}}{}
\end{thm}

This is \cref{thm:adopt-exact}.  \emph{True} means true in \rga's omega model
($\isn{omv}\;\ldots\;\ulcorner\mathrm{True}\urcorner$), and \emph{accepts} means that
\rga\ derives the acceptance.  The statements are in \isn{rga}; $\isn{gzthm}\;w\;\Gamma\;c$
says that some valid source list with flag $w$, all of whose judgments are well
formed, contains $\Gamma \vdash c$.  The proofs are outlined; they use \rga's own
soundness and consistency, and the derivation of \cref{sec:app-sets:con} does not.

\begin{enumerate}
\item \emph{Completeness} (\isn{cz\_chkS\_complete}, \isn{CX\_ComplS}).  The
  relations of the rows are HOL predicates $R\;P\;\Gamma\;c$ on proof lists
  (\isn{cz\_DR}~$Rs$ is their disjunction), and \isn{cz\_grd} conjoins the node guard
  $\isn{cz\_ngd}\;\Gamma\;c$ (every hypothesis a formula, the conclusion a formula or a
  variable payload $v_w \lor \neg v_w$).
  \begin{enumerate}
  \item \emph{The compiler} (\isn{cz\_compl\_genG}): induction on the source list $P$,
    with motive \emph{if $P$ is valid for $\isn{gz\_zder}\;D_n\;A_x\;w$ and well formed,
    some list $Q$ is valid for the row relations, all its lines are guarded, and
    every judgment of $P$ is a line of $Q$}.  The step, \isn{cz\_compl\_stepG}, is a
    rule induction over the seventeen source rules; each case extends $Q$ by the lines
    that compile one source step (a renaming chain for substitution, payload lines
    for the instances and the schema matrices, guarded because the source lines are
    formulas).
  \item \emph{Guarded lists are valid for the node-guarded relations}
    $\isn{cz\_relS}$: \isn{cz\_DR\_grd\_valid}; hence
    \isn{cz\_compl\_relS}.
  \item \emph{The rows fire on their relations} (\isn{cz\_tblS\_crows}: an instance of
    the row interface \isn{crows}, with the fires lemmas of the inner-guarded rows and
    \isn{cz\_ngIdx\_iff} for the node guard).
  \item \emph{Acceptance}: \isn{cz\_acceptS\_of\_mem} adds at the head the judgment
    $\emptyset \vdash c$, justified by the guarded weakening row from its occurrence
    in $Q$, and applies \isn{crows\_accept}, which is the generic
    checker's \isn{chkG\_iChkD\_accept\_of\_parts}: \rga\ derives the acceptance of
    the code of a list that is valid for the table's reading.
  \end{enumerate}
\item \emph{Soundness of acceptance} (\isn{cz\_tblS\_accept\_thm}, \isn{CX\_ReadT}).
  \begin{enumerate}
  \item \emph{Read-back} (\isn{cz\_tblS\_accept\_read}, from \isn{crows\_exact.cxr\_accept}):
    an \rga\ derivation of acceptance at $\bar L$ gives, through the generic checker's
    \isn{chkG\_iChkD\_genuine\_proves} (closed faithfulness), a list $P$ with $L = \ulcorner P\urcorner$ that proves $\emptyset \vdash c$
    for the relaxed node-guarded relations $\isn{cz\_relS'}$ and is guarded.  The readings
    of the 26 rows (\isn{CX\_Read}; twenty lemmas $\isn{cz\_rd\_}\ast$, of which
    the generic \isn{cz\_rd\_axC} covers the seven closed-axiom rows) say that a
    row that fires at a guarded list reads as its relation.
  \item \emph{Admissibility} (\isn{cz\_relS\_adm}, \isn{CX\_Adm}): every formula line of a
    list valid for $\isn{cz\_relS'}$ is a theorem.  It is \isn{cz\_adm\_gen}, an
    induction on the list with motive \emph{every line is guarded, and every line whose
    conclusion is a formula is a theorem of the source over well-formed formulas},
    and one admissibility fact per row, collected in \isn{cz\_adm\_rlxW}, from the theoremhood kit of
    \isn{CX\_Thm} (appending proofs, \isn{gzthm\_wk}, excluded middle \isn{gzthm\_em},
    closure under renaming \isn{gzthm\_ren}); payload lines are inert
    (\isn{cz\_payload\_inert}).
  \end{enumerate}
  Steps 1 and 2 give \isn{cz\_tblS\_accept\_iff}; at the absurdity, the code equation
  \isn{cz\_badE\_num} gives \isn{cz\_tblZFCS\_accept\_iff}.
\item \emph{Truth} (\isn{cz\_ConOf\_true\_iffG}, \isn{CX\_ExactS}).  Left to right:
  an \rga\ derivation of acceptance at $\bar L$ is true in the omega model
  (\isn{rga\_provable\_omv}), while the truth of the universal gives the truth of its
  instance at $\bar L$, the negation of the acceptance (\isn{omv\_Aapp\_inv},
  \isn{om\_hstep\_rev\_omv}); determinacy of the omega evaluation (\isn{omv\_unique})
  excludes both.  Right to left: the checker atom is decided at every numeral
  (\isn{gfold\_hq\_iChkD}), so by \rga's disjunction property (\isn{ir\_disj\_prop})
  and the hypothesis every numeral instance of the negation is derivable, and a
  universal all of whose numeral instances are derivable is true
  (\isn{omv\_all\_of\_instances}).  With step 2 at the absurdity this is
  \isn{cz\_tblZFCS\_true\_iff}.
\end{enumerate}
The checker also accepts the variable payloads $v_w \lor \neg v_w$, which are not
formulas (\isn{cz\_tblS\_accepts\_iff}), which is why the equivalence of step 2 is
stated at formulas.  The truth reading concerns the coded natural-deduction calculus
over well-formed proofs; its relation to textbook \zfc\ goes through the links
listed in \cref{sec:transl:assumed}, on what is assumed and not mechanized.

\section{The Type Calculi and Their Reading at Sets: Proofs}
\label{sec:app-types}

This appendix gives the proofs behind \cref{sec:tcalc,sec:tsets}. It
has seven parts. The presupposition lemma
(Appendix~\ref{sec:app-types:pres}) is transcribed in full: the rule
induction, a case table for all 65 rules, and the hardest cases
worked. The generic semantic layer and its soundness
(Appendix~\ref{sec:app-types:gen}) and the instance at sets
(Appendix~\ref{sec:app-types:sets}) are a \emph{structured sketch}:
the induction, the locale assumptions and the shape of the semantic
judgments are stated exactly, the general rules and the formers other
than $\Pi$ are summarized by name, and the product type at sets is
worked in full (formation, introduction, elimination and computation).
Consistency at sets (Appendix~\ref{sec:app-types:con}) is transcribed
in full, for the calculi with and without the universe. The erasure
into Smith's rules (Appendix~\ref{sec:app-types:smith}) is a
structured sketch with one former case worked, together with the
derivation of uniqueness of identity proofs from Smith's eliminator.
Smith's two-valued interpretation (Appendix~\ref{sec:app-types:phi}) is
transcribed in full.  The term model (Appendix~\ref{sec:app-types:tm}) is
a structured sketch with the closure theorem, the recursor's case, the
simulations and the headlines worked.
Every statement below is a theorem of Isabelle/HOL, a classical fact;
steps that are derivations inside the set calculus say so and name its
tag set.

\providecommand{\trT}[2]{\mathcal T_{#1}(#2)}	%
\providecommand{\trO}[2]{\mathcal O_{#1}(#2)}	%
\providecommand{\extd}{\succeq}	%
\providecommand{\kp}[2]{\langle #1,#2\rangle_{\mathsf K}}	%
\providecommand{\pres}{\mathrm{pres}}	%

\paragraph{Notation.}  The source syntax is that of \cref{sec:tcalc}.
Source variables are $v_0, v_1, \ldots$ (\isn{gmlV}). For a
substitution $\sigma$ from variables to objects, $A[\sigma]$ and
$a[\sigma]$ are the simultaneous substitutions (\isn{gml\_subT},
\isn{gml\_subO}). $B[a]$ instantiates the innermost variable by $a$
and lowers the others (\isn{gml\_instT}, \isn{gml\_instO}), and $d[a,b]$
instantiates index~1 by $a$ and index~0 by $b$ (\isn{gml\_inst2O}).
$\uparrow\!A$ and $\uparrow\!a$ are weakening by one variable
(\isn{gml\_liftT}, \isn{gml\_liftO}), and $B^{+}$ is weakening under
one binder (\isn{gml\_renT} at the lifted successor), so that
$B^{+}$ is a type over $\uparrow\!A, A, \Gamma$ when $B$ is one over
$A, \Gamma$. The eliminators' motive substitutions are
$C^{\Sigma} = C[\mathsf{pair}(v_1, v_0), v_2, v_3, \ldots]$
(\isn{gml\_mPair}), $C^{\mathrm{inl}} = C[\mathsf{inl}(v_0), v_1,
\ldots]$ and $C^{\mathrm{inr}}$ (\isn{gml\_mInl}, \isn{gml\_mInr}), and
$C^{\Sx} = C[\Sx\,v_1, v_2, v_3, \ldots]$ (\isn{gml\_mSuc}). The
calculus $\mathsf M^{n}$ is \isn{gml\_derF}~$n$, so $\Mc = \mathsf
M^{\mathrm{True}}$ and $\Mfin = \mathsf M^{\mathrm{False}}$; ``$J$ is
derivable'' means derivable in $\mathsf M^n$ at the flag in question.
On the set side, $a \jS$, $a \seq b$, $x \smem a$ and $\sall$ are the
set interface of \cref{sec:gzf}; $\{x \in a \mid c\}$ abbreviates the
separation $\ssep(a, \lambda c)$ and $\{t \mid x \in a\}$ the
replacement $\srep(a, \lambda t)$, with $x$ the bound variable; $c[x]$
is the $\beta$-instance of an expression open in one variable.

\subsection{Presupposition}
\label{sec:app-types:pres}

\begin{thm}[Presupposition; classical]
\label{lem:app-types:pres}
For every flag $n$ and every judgment $J$, if $J$ is derivable in
$\mathsf M^n$ then $\pres_n(J)$ holds.
\isastmt{gml-der-pres}
\thmnames{\isn{gml\_der\_pres}}{}
\end{thm}

\noindent
The predicate $\pres_n$ (\isn{gml\_presJ}) is defined by cases on the
judgment form:
\begin{align*}
  \pres_n(\Jty{\Gamma}{A}) &= \mathrm{True}, &
  \pres_n(\Jteq{\Gamma}{A}{B}) &= \Jty{\Gamma}{A} \text{ and } \Jty{\Gamma}{B},\\
  \pres_n(\Jel{\Gamma}{a}{A}) &= \Jty{\Gamma}{A}, &
  \pres_n(\Jeleq{\Gamma}{a}{b}{A}) &= \Jel{\Gamma}{a}{A},\ \Jel{\Gamma}{b}{A}
    \text{ and } \Jty{\Gamma}{A},\\
  \pres_n(\Jmor{\Delta}{\sigma}{\Gamma}) &= \mathrm{True},
\end{align*}
each judgment on the right standing for its derivability in $\mathsf
M^n$. The corollaries \isn{gml\_der\_El\_Ty}, \isn{gml\_der\_ElEq\_El},
\isn{gml\_der\_ElEq\_El2}, \isn{gml\_der\_ElEq\_Ty},
\isn{gml\_der\_TyEq\_Ty1} and \isn{gml\_der\_TyEq\_Ty2} instantiate the
theorem at one form each. There is no hypothesis about the context.
The calculus has no context-formation judgment, so judgments over
lists whose entries are not types are derivable, and the theorem holds
for them as well: every rule that introduces a variable or a type
carries as a premise what its conclusion presupposes. The variable
rule carries the type of the variable, and the two rules of
functionality along equal morphisms carry the types of the entries
whose types change. No inversion lemma is used.

\paragraph{The derived rules the cases use.}  All are derivations in
$\mathsf M^n$ at every flag, proved in the theories GML\_Derived,
GML\_EqMor and GML\_Pres before the induction.
\begin{enumerate}
\item \emph{Weakening} (\isn{gml\_der\_wkTy}, \isn{gml\_der\_wkEl},
  \isn{gml\_der\_wkTyEq}): from $\Jty{\Gamma}{B}$ and a judgment over
  $\Gamma$, the weakened judgment over $B, \Gamma$. Each is the rule
  of substitution along the weakening morphism $\Jmor{B,\Gamma}{v_{i+1}}{\Gamma}$
  (\isn{gml\_d\_morWk}), with $A[v_{i+1}] = \uparrow\!A$.
  \emph{Weakening under one binder} (\isn{gml\_der\_wk1Ty}): from
  $\Jty{A,\Gamma}{C}$ and types $A$, $B$ over $\Gamma$,
  $\Jty{\uparrow\!A, B, \Gamma}{C^{+}}$, by substitution along the
  weakening morphism lifted under a binder (\isn{gml\_der\_mor\_wk1},
  from \isn{gml\_der\_morLift}).
\item \emph{Instantiation} (\isn{gml\_der\_mor\_inst},
  \isn{gml\_der\_instTy}, \isn{gml\_der\_instEl}): from
  $\Jel{\Gamma}{a}{A}$, the morphism $\Jmor{\Gamma}{(a, v_0, v_1,
  \ldots)}{A, \Gamma}$ by extension of the identity morphism
  (\isn{gml\_d\_morExt}, \isn{gml\_d\_morId}); substitution along it
  turns $\Jty{A,\Gamma}{B}$ into $\Jty{\Gamma}{B[a]}$ and
  $\Jel{A,\Gamma}{b}{B}$ into $\Jel{\Gamma}{b[a]}{B[a]}$. The
  two-variable form (\isn{gml\_der\_mor\_inst2}) extends once more: from
  $\Jel{\Gamma}{a}{A}$ and $\Jel{\Gamma}{b}{B[a]}$, a morphism from
  $\Gamma$ to $B, A, \Gamma$ sending $v_1$ to $a$ and $v_0$ to $b$.
\item \emph{Substitution of equal elements, derived}
  (\isn{gml\_der\_eqSubTy}, \isn{gml\_der\_eqSubEl}): from
  $\Jeleq{\Gamma}{a}{a'}{A}$ and $\Jty{A,\Gamma}{B}$,
  $\Jteq{\Gamma}{B[a]}{B[a']}$; the same for elements. The proof is
  the rule \isn{gml\_d\_eqMorTy} at $k = 1$ with the identity
  morphism as the tail, the entry-type premise vacuous at $k = 1$, and
  agreement from index~1 on. This derivation does not use the
  primitive rules \isn{gml\_d\_eqSubTy} and \isn{gml\_d\_eqSubEl}, and
  neither does the induction below; a check in GML\_Check enforces
  both facts.
\item \emph{Conversion of the head of a context}
  (\isn{gml\_der\_cc\_mor}, \isn{gml\_der\_ccTy}, \isn{gml\_der\_ccEl}):
  from $\Jteq{\Gamma}{A}{A'}$ and $\Jty{\Gamma}{A'}$, the identity
  substitution is a morphism from $A', \Gamma$ to $A, \Gamma$. The
  proof: the weakening morphism from $A', \Gamma$ to $\Gamma$; the
  variable rule gives $\Jel{A',\Gamma}{v_0}{\uparrow\!A'}$; weakening
  the symmetric equation gives $\Jteq{A',\Gamma}{\uparrow\!A'}{\uparrow\!A}$,
  and conversion gives $\Jel{A',\Gamma}{v_0}{\uparrow\!A}$; extension of
  the weakening morphism by $v_0$ is the identity substitution.
  Substitution along this morphism moves a type or an element judgment
  from $A, \Gamma$ to $A', \Gamma$, with the substitution the identity
  (\isn{gml\_sub\_var}).
\item \emph{Instantiation at equal families} (\isn{gml\_der\_instTyEq},
  \isn{gml\_der\_inst\_conv}): from $\Jel{\Gamma}{a}{A}$ and
  $\Jteq{A,\Gamma}{B}{B'}$, $\Jteq{\Gamma}{B[a]}{B'[a]}$, by
  substitution along the instantiation morphism. From
  $\Jeleq{\Gamma}{c}{c'}{X}$, $\Jteq{X,\Gamma}{C}{C'}$,
  $\Jel{\Gamma}{c'}{X}$ and $\Jty{X,\Gamma}{C}$, the equation
  $\Jteq{\Gamma}{C'[c']}{C[c]}$, by transitivity of the previous
  equation at $c'$ (symmetric) with the derived substitution of equal
  elements along $c' = c$.
\item \emph{The motive morphisms} (\isn{gml\_der\_mor\_mPair},
  \isn{gml\_der\_mor\_mInl}, \isn{gml\_der\_mor\_mInr},
  \isn{gml\_der\_mor\_mSuc}): the substitutions behind $C^{\Sigma}$,
  $C^{\mathrm{inl}}$, $C^{\mathrm{inr}}$ and $C^{\Sx}$ are morphisms,
  from $B, A, \Gamma$ to $\SigT{A}{B}, \Gamma$, from $A, \Gamma$ (resp.\
  $B, \Gamma$) to $A + B, \Gamma$, and from $C, \NT, \Gamma$ to $\NT,
  \Gamma$. Each is the double or single weakening morphism extended by
  the element $\mathsf{pair}(v_1, v_0)$, $\mathsf{inl}(v_0)$,
  $\mathsf{inr}(v_0)$ or $\Sx\,v_1$, typed by the introduction rule of
  the former at weakened premises.
\item \emph{Syntactic identities} (\isn{gml\_nf\_eta},
  \isn{gml\_nf\_splBeta}, \isn{gml\_nf\_caseL}, \isn{gml\_nf\_caseR},
  \isn{gml\_nf\_recS}): $B^{+}[v_0] = B$; $C^{\Sigma}[a, b] =
  C[\mathsf{pair}(a,b)]$; $C^{\mathrm{inl}}[a] = C[\mathsf{inl}(a)]$ and
  likewise for $\mathsf{inr}$; $C^{\Sx}[m, r] = C[\Sx\,m]$. Each is a
  computation with the substitution laws \isn{gml\_sub\_sub} and
  \isn{gml\_ren\_as\_sub}.
\item \emph{Morphisms from a tail} (\isn{gml\_der\_mor\_prefix}): if
  $k \le |\Gamma|$, $\Jmor{\Delta}{\sigma(k + \cdot)}{\mathrm{drop}_k
  \Gamma}$, and $\Jel{\Delta}{\sigma(i)}{(\Gamma!i)[\sigma(i+1+\cdot)]}$
  for every $i < k$, then $\Jmor{\Delta}{\sigma}{\Gamma}$. The proof
  is an induction on $k$ (arbitrary $\sigma$ and $\Gamma$): at
  $k+1$, write $\Gamma = A, \Gamma'$, apply the induction hypothesis to
  the shifted substitution $\sigma(1+\cdot)$ and $\Gamma'$, and extend
  by $\sigma(0)$ with \isn{gml\_d\_morExt}.
\end{enumerate}

\paragraph{Proof of \cref{lem:app-types:pres}.}  Rule induction over
\isn{gml\_derF} with the motive
\[
  P(n, J) \;\ldef\; \pres_n(J).
\]
In each case the derivations of the rule's premises are available
together with the induction hypothesis $\pres_n$ of each premise.
\Cref{sec:app-types:pres-table} lists the 65 cases. ``IH'' means that the
goal is a conjunction of facts given by the induction hypotheses or the
premises themselves, closed by the simplifier. The other cases build
the presupposed judgments with the rules named; the derived rules are
those of the list above. The six hardest cases follow the table.

{\small
\begin{longtable}{@{}p{0.2\linewidth}p{0.75\linewidth}@{}}
\caption{The cases of the presupposition induction. $(\dagger)$: worked below.}
\label{sec:app-types:pres-table}\\
\toprule
Rule & What closes the case\\
\midrule
\endfirsthead
\toprule
Rule & What closes the case\\
\midrule
\endhead
\bottomrule
\endfoot
hyp & $\Jty{A,\Gamma}{\uparrow\!A}$ by weakening $A$ by itself.\\
tyRefl, tySym, tyTrans, elRefl, elSym, elTrans, conv & IH.\\
convEq & conversion of both IH elements along the premise $A = B$; $\Jty{\Gamma}{B}$ by IH.\\
morEmp, morId, morWk, morExt, morComp, subTy & $\pres$ is True.\\
subTyEq, subEl, subElEq & substitution along the morphism premise applied to the IH judgments.\\
eqSubTy & instantiation of $B$ at $a$ and at $a'$ (IH of the premise).\\
eqSubEl & instantiation at $a$; at $a'$, instantiation then conversion along the derived $B[a'] = B[a]$; type by instantiation.\\
eqMorTy, eqMorEl & $(\dagger)$\\
piF, sigF, plusF, idF, finF, natF & $\pres$ is True.\\
piEq, sigEq & formation at $A$, $B$; formation at $A'$ with $B'$ moved to $A', \Gamma$ by conversion of the context head.\\
lamI & $\Pi$-formation from $A$ and the IH type of the body.\\
xi & two $\lambda$-introductions and $\Pi$-formation.\\
appE, splE, caseE, finE, recE & instantiation of the motive (or codomain) at the scrutinee (or argument).\\
appEq & two applications, the second converted along the derived $B[a'] = B[a]$; type by instantiation.\\
beta, eta & $(\dagger)$\\
pairI & $\Sigma$-formation, $\Jty{\Gamma}{A}$ from the IH of $a$.\\
pairEq & two pair introductions, the second component converted along the derived $B[a] = B[a']$; $\Sigma$-formation.\\
splEq, caseEq, finEq & as recEq $(\dagger)$, with the motive morphism of $\Sigma$, of the two injections, or none.\\
splBeta, caseBetaL, caseBetaR & as recBetaS $(\dagger)$: introduction of the scrutinee, the eliminator at it, the branch instantiated by the two-variable (or one-variable) morphism and the identity of item~7.\\
plusEq & two $+$-formations.\\
inlI, inrI, inlEq, inrEq & the injection introduction (twice for the congruences) and $+$-formation.\\
idEq & formation at $A, a, b$; formation at $A', a', b'$ with $a'$, $b'$ converted along $A = A'$.\\
reflI & identity formation at $A, a, a$.\\
idE & IH ($\Jty{\Gamma}{A}$ from the IH of $a$).\\
idUIP & $(\dagger)$\\
finI, zeroI, sucI & formation of $\Fin{k}$ or $\NT$.\\
finBeta & the eliminator at $\FinEl{k}{j}$ (finite introduction); the branch $cs!j$ from the premise; instantiation.\\
sucEq & two successor introductions and $\NT$-formation.\\
recEq & $(\dagger)$\\
recBeta0 & the recursor at $0$, the premise $z$, instantiation at $0$.\\
recBetaS & $(\dagger)$\\
\end{longtable}
}

\paragraph{Case eqMorTy.}  The premises are (i) $\Jty{\Gamma}{B}$;
(ii) $k \le |\Gamma|$; (iii) $\Jmor{\Delta}{\sigma(k+\cdot)}{\mathrm{drop}_k\Gamma}$;
(iv) $\Jty{\mathrm{drop}_{i+1}\Gamma}{\Gamma!i}$ for every $i$ with
$i + 1 < k$; (v) $\Jeleq{\Delta}{\sigma(i)}{\sigma'(i)}{(\Gamma!i)[\sigma(i+1+\cdot)]}$
for every $i < k$; (vi) $\sigma'(i) = \sigma(i)$ for every $i \ge k$.
The goal is $\Jty{\Delta}{B[\sigma]}$ and $\Jty{\Delta}{B[\sigma']}$.
\begin{enumerate}
\item From the induction hypothesis of (v): for every $i < k$,
  $\Jel{\Delta}{\sigma(i)}{(\Gamma!i)[\sigma(i+1+\cdot)]}$ and
  $\Jel{\Delta}{\sigma'(i)}{(\Gamma!i)[\sigma(i+1+\cdot)]}$. Both are
  typed at the entry substituted by the \emph{first} substitution.
\item $\Jmor{\Delta}{\sigma}{\Gamma}$, by the tail lemma (item~8) from
  (iii), (ii) and the first half of step~1 (\isn{gml\_der\_eqMor\_morL}).
\item $\Jmor{\Delta}{\sigma'}{\Gamma}$ (\isn{gml\_der\_eqMor\_morR}).
  The tail lemma applies to $\sigma'$: its tail equals that of $\sigma$
  by (vi), so (iii) serves. For the components, step~1 types
  $\sigma'(i)$ at $(\Gamma!i)[\sigma(i+1+\cdot)]$, while the tail lemma
  needs it at $(\Gamma!i)[\sigma'(i+1+\cdot)]$. If $i + 1 = k$, the two
  substitutions agree from $i+1$ on by (vi), and the types coincide.
  If $i + 1 < k$, the rule eqMorTy \emph{itself} (the constructor
  \isn{gml\_d\_eqMorTy}, not the induction hypothesis), applied at the
  shorter context $\mathrm{drop}_{i+1}\Gamma$ with $k' = k - (i+1)$,
  the type $\Gamma!i$ (premise (iv)), the shifted substitutions
  $\sigma(i+1+\cdot)$ and $\sigma'(i+1+\cdot)$, the tail (iii) and the
  shifted premises (iv), (v), (vi), gives
  $\Jteq{\Delta}{(\Gamma!i)[\sigma(i+1+\cdot)]}{(\Gamma!i)[\sigma'(i+1+\cdot)]}$
  (\isn{gml\_der\_eqMor\_conv}); conversion closes. The bookkeeping is
  arithmetic on indices: $\mathrm{drop}_{k'}(\mathrm{drop}_{i+1}\Gamma)
  = \mathrm{drop}_k\Gamma$, $(\mathrm{drop}_{i+1}\Gamma)!j = \Gamma!(i+1+j)$.
  This step is the reason for premise (iv): without it the rule at the
  shorter context has no type premise.
\item Substitution of (i) along the morphisms of steps~2 and~3 gives
  the two goals.
\end{enumerate}

\paragraph{Case eqMorEl.}  The premises are those of eqMorTy with (i)
replaced by $\Jel{\Gamma}{b}{B}$, and the goal is $\Jel{\Delta}{b[\sigma]}{B[\sigma]}$,
$\Jel{\Delta}{b[\sigma']}{B[\sigma]}$ and $\Jty{\Delta}{B[\sigma]}$.
Steps~1--3 are as above. $\Jty{\Gamma}{B}$ comes from the induction
hypothesis of (i), and the rule eqMorTy at $B$ with the same premises
gives $\Jteq{\Delta}{B[\sigma]}{B[\sigma']}$. Substitution of $b$
along $\sigma$ gives the first goal; along $\sigma'$, followed by
conversion along the symmetric equation, the second; substitution of
$B$ along $\sigma$ the third.

\paragraph{Case recEq (the congruences).}  The premises are (i)
$\Jty{\NT,\Gamma}{C}$; (ii) $\Jteq{\NT,\Gamma}{C}{C'}$; (iii)
$\Jeleq{\Gamma}{z}{z'}{C[0]}$; (iv)
$\Jeleq{C,\NT,\Gamma}{s}{s'}{C^{\Sx}}$; (v) $\Jeleq{\Gamma}{n}{n'}{\NT}$.
The goal is $\Jel{\Gamma}{\recN_C(z,s,n)}{C[n]}$,
$\Jel{\Gamma}{\recN_{C'}(z',s',n')}{C[n]}$ and $\Jty{\Gamma}{C[n]}$.
The second element must be typed at the \emph{first} motive and
argument, and its own data live over different motives and contexts.
\begin{enumerate}
\item From the induction hypotheses: $\Jty{\NT,\Gamma}{C'}$ (of (ii));
  $z$ and $z'$ in $C[0]$ (of (iii)); $s$ and $s'$ in $C^{\Sx}$ over
  $C, \NT, \Gamma$ (of (iv)); $n$ and $n'$ in $\NT$ (of (v)).
\item $\Jel{\Gamma}{z'}{C'[0]}$: conversion along $C[0] = C'[0]$,
  instantiation at equal families (item~5) at $0$ (zero introduction).
\item $\Jteq{C',\NT,\Gamma}{C^{\Sx}}{C'^{\Sx}}$: substitution of (ii)
  along the motive morphism of item~6 at $C'$, from $C', \NT, \Gamma$ to
  $\NT, \Gamma$.
\item $\Jel{C',\NT,\Gamma}{s'}{C'^{\Sx}}$: first move $s'$ from the
  context $C, \NT, \Gamma$ to $C', \NT, \Gamma$ by conversion of the
  context head along (ii) (item~4, which needs $\Jty{\NT,\Gamma}{C'}$),
  then convert along step~3.
\item $\Jel{\Gamma}{\recN_{C'}(z', s', n')}{C'[n']}$ by the recursor
  rule at the data of steps~1, 2 and~4.
\item Convert step~5 along $\Jteq{\Gamma}{C'[n']}{C[n]}$, the second
  half of item~5 at (v) and (ii), with $n'$ and $C$ typed by step~1 and
  (i). This is the second goal.
\item The first goal is the recursor rule at the original data; the
  third is instantiation of (i) at $n$.
\end{enumerate}
The cases splEq, caseEq and finEq follow the same pattern. splEq
moves its branch $d'$ from $C^{\Sigma}$ to $C'^{\Sigma}$ along the
motive morphism of $\Sigma$ (no context change, since the branch
context $B, A, \Gamma$ does not mention the motive); caseEq does the
same for both branches with the two injection morphisms; finEq converts
each branch $cs'!m$ along $C[\FinEl{k}{m}] = C'[\FinEl{k}{m}]$.

\paragraph{Case beta.}  The premises are $\Jty{A,\Gamma}{B}$,
$\Jel{A,\Gamma}{b}{B}$ and $\Jel{\Gamma}{a}{A}$; the induction
hypothesis of the last gives $\Jty{\Gamma}{A}$. Then
$\lambda$-introduction gives $\Jel{\Gamma}{\lambda_A b}{\PiT{A}{B}}$
and application gives $\Jel{\Gamma}{(\lambda_A b)\,a}{B[a]}$;
instantiation gives $\Jel{\Gamma}{b[a]}{B[a]}$ and $\Jty{\Gamma}{B[a]}$.

\paragraph{Case eta.}  The premises are $\Jty{\Gamma}{A}$,
$\Jty{A,\Gamma}{B}$ and $\Jel{\Gamma}{f}{\PiT{A}{B}}$; the goal is that
$\lambda_A((\uparrow\!f)\,v_0)$ and $f$ are elements of $\PiT{A}{B}$
and that $\PiT{A}{B}$ is a type.
\begin{enumerate}
\item Weakening $f$ by $A$: $\Jel{A,\Gamma}{\uparrow\!f}{\PiT{\uparrow\!A}{B^{+}}}$.
\item Weakening under one binder: $\Jty{\uparrow\!A, A, \Gamma}{B^{+}}$.
\item The variable rule: $\Jel{A,\Gamma}{v_0}{\uparrow\!A}$.
\item Application at steps~1--3: $\Jel{A,\Gamma}{(\uparrow\!f)\,v_0}{B^{+}[v_0]}$,
  and $B^{+}[v_0] = B$ by item~7.
\item $\lambda$-introduction at $A$ and step~4 gives the first goal;
  the second is the premise; $\Pi$-formation gives the third.
\end{enumerate}

\paragraph{Case recBetaS (the computation rules).}  The premises are
$\Jty{\NT,\Gamma}{C}$, $\Jel{\Gamma}{z}{C[0]}$,
$\Jel{C,\NT,\Gamma}{s}{C^{\Sx}}$ and $\Jel{\Gamma}{n}{\NT}$; the goal
is that $\recN_C(z,s,\Sx\,n)$ and $s[n, \recN_C(z,s,n)]$ are elements
of $C[\Sx\,n]$, and that $C[\Sx\,n]$ is a type.
\begin{enumerate}
\item $\Jel{\Gamma}{\Sx\,n}{\NT}$ by the successor rule, and
  $\Jel{\Gamma}{r}{C[n]}$ for $r = \recN_C(z,s,n)$ by the recursor rule.
\item The two-variable morphism of item~2 at $n$ and $r$ goes from
  $\Gamma$ to $C, \NT, \Gamma$; substitution of $s$ along it gives
  $\Jel{\Gamma}{s[n, r]}{C^{\Sx}[n, r]}$, and $C^{\Sx}[n, r] = C[\Sx\,n]$
  by item~7.
\item The recursor rule at $\Sx\,n$ gives the first goal; instantiation
  at $\Sx\,n$ the third.
\end{enumerate}
splBeta is the same with pair introduction in step~1, the morphism at
$a$, $b$ in step~2 and the identity $C^{\Sigma}[a,b] = C[\mathsf{pair}(a,b)]$;
caseBetaL and caseBetaR use one-variable instantiation and the
identities for the injections.

\paragraph{Case idUIP.}  The premises are $\Jel{\Gamma}{c}{\IdT{A}{a}{b}}$,
$\Jel{\Gamma}{a}{A}$ and $\Jel{\Gamma}{b}{A}$. The goal is that $c$
and $\refl$ are elements of $\IdT{A}{a}{b}$ and that this is a type.
The type comes from the induction hypothesis of the first premise.
For $\refl$: reflexivity introduction gives
$\Jel{\Gamma}{\refl}{\IdT{A}{a}{a}}$; the identity congruence at
$A = A$, $a = a$ and $a = b$ (the last by reflection, rule idE, from
$c$) gives $\Jteq{\Gamma}{\IdT{A}{a}{a}}{\IdT{A}{a}{b}}$; conversion
closes.

\paragraph{The twin with one universe.}  \isn{gml\_uder\_pres}
(GML\_Univ/GMU\_Pres) is the same theorem for \isn{gml\_uderF}, with
the same statement shape, the same derived rules (GMU\_Derived,
GMU\_EqMor) and the same 65 cases, plus 19 universe cases. The theory
is generated from GML\_Pres by renaming, with the universe cases
inserted from a fragment file (GML\_Sets/\texttt{tools/pres\_univ.frag},
by the generator \texttt{gen\_all.py} of the same directory). The
universe cases: uF, tF and the six code introductions are closed by
$\Jty{\Gamma}{\UT}$ or have $\pres$ True; tEq by two decodings; the
four code congruences by two code introductions and $\Jty{\Gamma}{\UT}$:
for the codes of $\Pi$ and $\Sigma$ the second introduction has its
family moved along $\Jteq{\Gamma}{\TdT{a}}{\TdT{a'}}$ (rule tEq) by
conversion of the context head, for the identity code its two arguments
are converted along that equation, and the code of $+$ needs neither; the six decoding equations by the
decoding of the code introduction on one side and the formation of the
decoded former on the other.

\paragraph{Scope.}  The presupposition lemmas are about derivability
in the calculi only. No soundness or consistency theorem of this paper
depends on them: GML\_Pres is not imported by any theory on the path to
GML\_Con.

\subsection{The generic semantic layer and its soundness (structured sketch)}
\label{sec:app-types:gen}

\paragraph{The rule locales and the rule induction.}  The locale
\isn{gml\_rules\_fin} fixes five predicates $\mathit{Ty}$,
$\mathit{TyEq}$, $\mathit{El}$, $\mathit{ElEq}$ and $\mathit{Mor}$ on
source judgments and assumes, for each of the 57 rules of $\Mfin$, the
rule's statement with $\mathsf M^n$ replaced by these predicates (the
assumptions \isn{gml\_m\_hyp}, \ldots, \isn{gml\_m\_finBeta}).
\isn{gml\_rules} adds the eight rules of $\NT$. Let
$\mathit{holds}(J)$ be the predicate of $J$'s form applied to $J$'s
data (\isn{gml\_holds}).

\begin{thm}[Derivable judgments hold in the reading; classical]
\label{lem:app-types:sound}
In \isn{gml\_rules}: if $J$ is derivable in $\mathsf M^n$, then
$\mathit{holds}(J)$. In \isn{gml\_rules\_fin}: if $J$ is derivable in
$\mathsf M^n$ and $n$ is False, then $\mathit{holds}(J)$.
\thmnames{\isn{gml\_rules.gml\_sound}, \isn{gml\_rules\_fin.gml\_sound\_fin}}{}
\end{thm}

\noindent
The proof is one rule induction over \isn{gml\_derF} with the motive
$\mathit{holds}(J)$ (and, in the second form, $\neg n \Rightarrow
\mathit{holds}(J)$). Each case is closed by the assumption of its rule
applied to the induction hypotheses; the eight cases of $\NT$ are
vacuous in the second form, since those rules conclude only at
$n = $ True. The universe twin is \isn{gml\_urules.gml\_usound} over
the 84 rules. All the work is in showing that particular predicates
satisfy the locale: at sets, the semantic judgments of the generic
layer (below); for the comparison with Smith's rules, the readings by
pairs of target substitutions of a second, separate semantic layer
(Appendix~\ref{sec:app-types:smith}), whose target is the explicit
transcription or $\TTa$.

\paragraph{The set interface.}  The predicates at sets are defined
over an abstract calculus $\vdash$ with a set interface, the locale
\isn{gsetW}: a well-formedness predicate $W$, a head-step relation, the
sethood, equality, membership and set-quantifier constructors with
their substitution and well-formedness laws, and the core rules
\isn{gs\_eq\_refl}, \ldots, \isn{gs\_not\_allE}. The core rules say:
equality between sets is reflexive and symmetric and its sides are
sets; equal sets substitute in every well-formed expression
(\isn{gs\_eq\_subs}, Leibniz's law); equality and membership between
sets are decided (\isn{gs\_eqTI}, \isn{gs\_memTI}, the \emph{gates});
members of sets are sets (\isn{gs\_memS}); and the set quantifier has
introduction at a fresh set variable, elimination at a set, and the two
negative rules.

\paragraph{The generic layer.}  The locale \isn{gml\_jsig} extends
\isn{gsetW} by a translation of the source syntax in
\emph{closing-substitution form}: for a substitution $\tau$ of set
expressions for source variables and a reserved expression $u$, the set
expressions $\trT{\tau,u}{A}$ and $\trO{\tau,u}{a}$ (\isn{cT},
\isn{cO}). Its assumptions are the commutation laws: substitution of
set expressions passes inside (\isn{gml\_c\_subfT}); a source
substitution becomes composition, $\trT{\tau,u}{A[\sigma]} =
\trT{\trO{\tau,u}{\sigma(\cdot)},u}{A}$ (\isn{gml\_c\_subT}); variables
read their component, $\trO{\tau,u}{v_i} = \tau(i)$ (\isn{gml\_c\_var});
weakening shifts $\tau$ (\isn{gml\_c\_liftT}); translations of
well-formed data are well formed (\isn{gml\_c\_WT}); and the
instantiations are defined from substitution. The layer also fixes a
reserved term $g_U$ and a finite set $\mathit{Base}$ of base
hypotheses. Below $u$ is always $g_U$ and is suppressed: $\trT{\tau}{A}
= \trT{\tau,g_U}{A}$. Under a binder, $\tau^{\Uparrow}$ is $\tau$ lifted
by one (\isn{subf\_lift}), with $g_U$ lifted along, so that
$\trT{x::\tau}{B} = \trT{\tau^{\Uparrow}}{B}[x]$
(\isn{gml\_c\_ext\_bsub}); in $\trT{\tau^{\Uparrow}}{B}$ the suppressed
reserved term is the lifted one.

\begin{defi}[The semantic judgments]
\label{lem:app-types:judg}
Write $\Delta' \extd \Delta$ when every formula derivable from $\Delta$
is derivable from $\Delta'$. A closing substitution $\tau$
\emph{satisfies} $\Gamma$ at $\Delta$ (\isn{gml\_sat}) when, for
$\Gamma = A_0, A_1, \ldots$, each $\Delta \vdash \tau(i) \jS$ and
$\Delta \vdash \tau(i) \smem \trT{\tau(i+1+\cdot)}{A_i}$.
$\mathrm{ok}(\Delta, \tau, \Gamma)$ (\isn{gml\_ok}) means: $\Delta$ is a
well-formed context, $\Delta \extd \mathit{Base}$, every $\tau(i)$ is
well formed, and $\tau$ satisfies $\Gamma$ at $\Delta$. The five
judgments (\isn{gml\_Ty}, \ldots, \isn{gml\_Mor}) quantify over all
$\Delta$ and $\tau$ with $\mathrm{ok}(\Delta, \tau, \Gamma)$:
\begin{align*}
  \mathit{Ty}(\Gamma, A) &\iff \Delta \vdash \trT{\tau}{A} \jS,\\
  \mathit{TyEq}(\Gamma, A, B) &\iff \Delta \vdash \trT{\tau}{A} \seq \trT{\tau}{B},\\
  \mathit{El}(\Gamma, a, A) &\iff \Delta \vdash \trT{\tau}{A} \jS \text{ and }
    \Delta \vdash \trO{\tau}{a} \smem \trT{\tau}{A},\\
  \mathit{ElEq}(\Gamma, a, b, A) &\iff \text{those two, and }
    \Delta \vdash \trO{\tau}{a} \seq \trO{\tau}{b},\\
  \mathit{Mor}(\Delta_0, \sigma, \Gamma) &\iff \text{for every }
    \mathrm{ok}(\Theta, \tau, \Delta_0):\ \mathrm{ok}(\Theta, \trO{\tau}{\sigma(\cdot)}, \Gamma).
\end{align*}
\thmnames{\isn{gml\_sat}, \isn{gml\_ok}}{}
\end{defi}

\noindent
Four features of these judgments matter. (1) There is \emph{one}
closing substitution, not a pair: unlike the reading of
Appendix~\ref{sec:app-types:smith}, this one is not a
partial-equivalence-relation reading. (2) An equality judgment holds
when the set calculus \emph{derives} the set equation; it is not a
conversion. (3) The judgments are monotone in the target context:
from $\mathrm{ok}(\Delta, \tau, \Gamma)$, a well-formed $\Delta' \extd
\Delta$ and a set $x$ with $\Delta' \vdash x \smem \trT{\tau}{A}$, the
extension $\mathrm{ok}(\Delta', x::\tau, A::\Gamma)$ follows
(\isn{gml\_ok\_ext}). Every family statement below is therefore
quantified over such extensions. (4) The validity of the source
context is never assumed.

\paragraph{The families.}  \isn{gml\_fam\_S} is the shape every former
rule consumes. If $\mathit{Ty}(A::\Gamma, B)$ and $\mathrm{ok}(\Delta,
\tau, \Gamma)$, then for every well-formed $\Delta' \extd \Delta$ and
every $x$ with $\Delta' \vdash x \jS$ and $\Delta' \vdash x \smem
\trT{\tau}{A}$:
\[
  \Delta' \vdash \trT{\tau^{\Uparrow}}{B}[x] \jS.
\]
The proof: \isn{gml\_ok\_ext} gives $\mathrm{ok}(\Delta', x::\tau,
A::\Gamma)$, the definition of $\mathit{Ty}$ gives $\Delta' \vdash
\trT{x::\tau}{B} \jS$, and \isn{gml\_c\_ext\_bsub} rewrites. The same
holds for membership of an open element (\isn{gml\_fam\_M}), for
equations (\isn{gml\_fam\_Eq}, \isn{gml\_famT\_Eq}), and for families
in two variables (\isn{gml\_fam2\_M}). Write $\mathrm{Fam}_\Delta(a,b)$
for the hypothesis ``$\Delta' \vdash b[x] \jS$ at every well-formed
$\Delta' \extd \Delta$ and every set $x$ with $\Delta' \vdash x \smem
a$''.

\paragraph{The general rules.}  The 22 general rules are proved once,
in \isn{gml\_jsig}, as the lemmas \isn{gml\_s\_hyp}, \ldots,
\isn{gml\_s\_eqMorEl} (the collection \isn{gml\_s\_general}). The
variable rule reads the head of a satisfying substitution
(\isn{gml\_ok\_hd}); the equality rules are those of set equality
(\isn{gs\_eq\_refl}, \isn{gs\_eq\_sym}, \isn{gs\_eq\_trans}, with
\isn{gs\_mem\_eqL} for the right side of an element equation);
conversion is \isn{gs\_mem\_eqR}; the morphism generators are
\isn{gml\_ok\_tl} and \isn{gml\_ok\_ext}; substitution along a morphism
is composition (\isn{gml\_c\_subT}). Substitution of equal elements at
the last variable is Leibniz's law for an open expression
(\isn{gml\_leib\_eq}, from \isn{gs\_eq\_subs} at a fresh variable), and
functionality along equal morphisms changes the first $k$ components of
the closing substitution one at a time (\isn{gml\_leib\_chain}, which
assumes sethood only of the starting expression). That the image of the
\emph{first} substitution satisfies the source context comes from
\isn{gml\_eqMor\_ok}: its tail by the morphism premise, its leading
components by the element-equality premises. The premise on the entry
types is not used here; it exists for the presupposition lemma.

\paragraph{The former locales.}  Each former has a locale of set-level
facts with the prefix \isn{gml\_a\_} (\isn{gml\_api} for $\Pi$,
\isn{gml\_asg}, \isn{gml\_apl}, \isn{gml\_aid}, \isn{gml\_afin},
\isn{gml\_anat}), and a generic locale over \isn{gml\_jsig} that adds
the translation clauses of the former and proves its semantic rules
(\isn{gml\_jpi}, \ldots, \isn{gml\_jnat}). For $\Pi$, \isn{gml\_api}
fixes set formers $g_\Pi$, $g_\lambda$, $g_{\mathrm{app}}$ and assumes,
at every well-formed $\Delta$, every set $a$ and every well-formed $b$
open in one variable:
\begin{itemize}
\item \isn{gml\_a\_pi\_S}: if $\mathrm{Fam}_\Delta(a, b)$, then
  $\Delta \vdash g_\Pi(a, b) \jS$;
\item \isn{gml\_a\_lam\_mem}: if moreover $\Delta' \vdash t[x] \smem
  b[x]$ at every extension and every member $x$ of $a$, then $\Delta
  \vdash g_\lambda(a, t) \smem g_\Pi(a, b)$;
\item \isn{gml\_a\_app\_mem}: if $\mathrm{Fam}_\Delta(a, b)$, $\Delta
  \vdash f \smem g_\Pi(a, b)$, $\Delta \vdash x \jS$ and $\Delta \vdash x
  \smem a$, then $\Delta \vdash g_{\mathrm{app}}(f, x) \smem b[x]$;
\item \isn{gml\_a\_beta\_eq}: under the hypotheses of the second item
  and $x$ a set member of $a$, $\Delta \vdash g_{\mathrm{app}}(g_\lambda(a,
  t), x) \seq t[x]$;
\end{itemize}
and the four congruences \isn{gml\_a\_pi\_cong}, \isn{gml\_a\_lam\_cong},
\isn{gml\_a\_eta} and \isn{gml\_a\_app\_cong}. \isn{gml\_jpi} adds the
clauses $\trT{\tau}{\PiT{A}{B}} = g_\Pi(\trT{\tau}{A},
\trT{\tau^{\Uparrow}}{B})$, $\trO{\tau}{\lambda_A b} =
g_\lambda(\trT{\tau}{A}, \trO{\tau^{\Uparrow}}{b})$ and
$\trO{\tau}{f\,a} = g_{\mathrm{app}}(\trO{\tau}{f}, \trO{\tau}{a})$.

As an example of how a semantic rule follows, here is the proof of the
application rule \isn{gml\_s\_appE}: from $\mathit{Ty}(A::\Gamma, B)$,
$\mathit{El}(\Gamma, f, \PiT{A}{B})$ and $\mathit{El}(\Gamma, a, A)$,
derive $\mathit{El}(\Gamma, f\,a, B[a])$. Fix $\mathrm{ok}(\Delta,
\tau, \Gamma)$.
\begin{enumerate}
\item The type: $\mathrm{ok}(\Delta, \trO{\tau}{a}::\tau, A::\Gamma)$
  by \isn{gml\_ok\_inst}, so $\Delta \vdash \trT{\trO{\tau}{a}::\tau}{B}
  \jS$, and $\trT{\trO{\tau}{a}::\tau}{B} = \trT{\tau}{B[a]}$
  (\isn{gml\_inst\_eq'}).
\item $\Delta \vdash \trO{\tau}{f} \smem g_\Pi(\trT{\tau}{A},
  \trT{\tau^{\Uparrow}}{B})$, from the hypothesis on $f$ and the clause
  for $\Pi$.
\item \isn{gml\_a\_app\_mem} at $a := \trT{\tau}{A}$, $b :=
  \trT{\tau^{\Uparrow}}{B}$ (well formed by \isn{gml\_ok\_Wsl}), the family
  hypothesis from \isn{gml\_fam\_S}, step~2, and $x := \trO{\tau}{a}$, a
  set (\isn{gml\_ElS}) and a member of $\trT{\tau}{A}$, gives $\Delta
  \vdash g_{\mathrm{app}}(\trO{\tau}{f}, \trO{\tau}{a}) \smem
  \trT{\tau^{\Uparrow}}{B}[\trO{\tau}{a}]$.
\item Rewriting with the clause for application and
  \isn{gml\_inst\_eq} turns this into $\Delta \vdash \trO{\tau}{f\,a}
  \smem \trT{\tau}{B[a]}$.
\end{enumerate}
The other seven $\Pi$ rules (\isn{gml\_s\_pi\_rules}) and the rules of
the other formers (\isn{gml\_s\_sg\_rules}, \isn{gml\_s\_pl\_rules},
\isn{gml\_s\_id\_rules}, \isn{gml\_s\_fin\_rules},
\isn{gml\_s\_nat\_rules}) follow the same pattern: unfold the
judgments, fix a satisfying substitution, supply the former locale's
assumption with families from \isn{gml\_fam\_S} and its relatives, and
rewrite with the translation clauses.

\paragraph{The bundles.}  \isn{gml\_jffall} is the union of the five
generic former locales without $\NT$, and \isn{gml\_jfall} adds
\isn{gml\_jnat}. The calculus of GML\_Sets is the instance
\isn{gml\_fsig} with the translation $\trT{\tau,u}{A} = \tau{\downarrow}
\llbracket A\rrbracket$, the set expression \isn{gml\_tT}~$A$ of the type
(each former mapped to its parameter, source variable $i$ to the set
variable $i$) under the substitution $\tau$; the reserved term is
ignored. The sublocale proofs \isn{gmlRF} (of \isn{gml\_ffall} into
\isn{gml\_rules\_fin} at the five semantic judgments) and \isn{gmlR}
(of \isn{gml\_fall} into \isn{gml\_rules}) discharge each rule
assumption by the corresponding semantic lemma. With
\cref{lem:app-types:sound} this gives \isn{gml\_interp\_fin} and
\isn{gml\_interp}: in every instance of the bundle, every judgment
derivable in $\Mfin$ (resp.\ in $\mathsf M^n$) holds in the sense of
\cref{lem:app-types:judg}.

\subsection{The instance at sets}
\label{sec:app-types:sets}

\paragraph{The two interfaces.}  The locale \isn{gml\_pib} is
\isn{gsetW} extended by nine package locales: extensionality (two sets
with the same members are equal), the empty set, pairing, union with a
bounded elimination, power set, separation at a condition decided on
the members of a set, replacement by an operation set-valued on them,
the bounded rule (a bounded set quantifier is decided where its body is
decided on the members, \isn{gs\_bati}), and conversion (a head step
inside a set expression preserves set equality, \isn{gs\_eq\_conv}).
\isn{gml\_nat} adds infinity (\isn{gsetW\_inf}): a set $\somega$
containing $\semp$ and closed under $x \mapsto \suni\{x, \{x, x\}\}$.
Neither interface contains set-level totality, foundation or choice.

\begin{lem}[The set calculus meets the interfaces; classical]
\label{lem:app-types:inst}
At every tag set $p$, the set calculus at $p$ (\isn{gzf\_ent}~$p$) with
its formers is an instance of \isn{gml\_pib}. If $\PInf \in p$, it is an
instance of \isn{gml\_nat}.
\thmnames{\isn{gml\_pib\_gzf}, \isn{gml\_nat\_gzf}}{}
\end{lem}

\noindent
The proof lists the untagged rules of the set calculus,
\isn{gzf\_ext}, \isn{gzf\_empty}, \isn{gzf\_pair}, \isn{gzf\_union},
\isn{gzf\_pow}, \isn{gzf\_sep}, \isn{gzf\_rep}, \isn{gzf\_bati} and
\isn{gzf\_conv}, and for the second form the tagged rule \isn{gzf\_inf}
at $\PInf \in p$. No bundle lemma of the set calculus is used, so none
of the listed foundation, choice and set-level totality rules enters
the dependency cone of the interpretation chain (test theory
\isn{GML\_Check}).

\paragraph{The formers.}  The sublocales \isn{gmlF} (of \isn{gml\_pib}
into \isn{gml\_ffall}) and \isn{gmlS} (of \isn{gml\_nat} into
\isn{gml\_fall}) instantiate the parameters as follows, with
$\mathit{Base} = \emptyset$ in both:
\begin{center}
\begin{tabular}{@{}ll@{}}
\toprule
source former & set expression\\
\midrule
$\PiT{A}{B}$, $\lambda_A t$, $f\,x$ & \isn{gml\_pi}, \isn{gml\_lam}, \isn{gml\_app} (below)\\
$\SigT{A}{B}$, $\mathsf{pair}$, $\mathsf{split}_C(d, c)$ & \isn{gml\_sig}, $\kp{\cdot}{\cdot}$, $d[\mathrm{fst}(c), \mathrm{snd}(c)]$ (\isn{gml\_split})\\
$A + B$, $\mathsf{inl}$, $\mathsf{inr}$, $\mathsf{case}_C$ & \isn{gml\_plus}, $\kp{\semp}{\cdot}$, $\kp{\{\semp,\semp\}}{\cdot}$, \isn{gml\_case}\\
$\IdT{A}{a}{b}$, $\refl$ & $\{z \in \{\semp,\semp\} \mid a \seq b\}$ (\isn{gml\_idS}), $\semp$\\
$\Fin{k}$, $\FinEl{k}{m}$, finite eliminator & the von Neumann numeral $k$ (\isn{gml\_vn}), numeral $m$, \isn{gml\_fr}\\
$\NT$, $0$, $\Sx$, $\recN$ & \isn{gml\_N}, $\semp$, $x \mapsto \suni\{x,\{x,x\}\}$ (\isn{gml\_suc}), \isn{gml\_ttrec}\\
\bottomrule
\end{tabular}
\end{center}
The motives of split, case, the finite eliminator and the recursor,
the type of the identity type, and the size of a finite eliminator are
dropped by $\lambda$-wrappers in the instantiation. In \isn{gmlF}, the
calculus without $\NT$, the parameters of $\NT$, $\Sx$ and $\recN$ are
closed dummies ($\semp$, the identity, $\semp$) that no rule of $\Mfin$
reaches. The locale assumptions are discharged by the set-level
theorems of the theories GML\_Pi, GML\_Sg, GML\_Pl, GML\_Id, GML\_Fin,
GML\_N and GML\_NRec, listed by name in GML\_Inst.

\paragraph{The product at sets.}  The rest of this subsection is the
product type at sets in full (theory GML\_Pi, locale \isn{gml\_pib}).
Every statement holds at every well-formed context $\Delta$ of the
calculus $\vdash$ of the interface.

\emph{Closing-form kit.}  The interface's separation, replacement,
union and bounded quantifiers take a body $\lambda c$; the kit restates
each at the $\beta$-instance $c[x]$ by the head step $(\lambda c)\,x
\leadsto c[x]$ (\isn{gml\_betaI}, \isn{gml\_betaE} by conversion,
\isn{gml\_betaEq} by \isn{gs\_eq\_conv}). Its side conditions are
stated uniformly over extensions: ``for every well-formed $\Delta'
\extd \Delta$ and every set $x$ with $\Delta' \vdash x \smem a$''.
\isn{gml\_sepS}, \isn{gml\_sepI}, \isn{gml\_sepD}: if $\Delta' \vdash
c[x]\,\jbool$ uniformly over extensions and members $x$ of $a$, then
$\{x \in a \mid c\}$ is a set whose set members are exactly the $y \in
a$ with $c[y]$. \isn{gml\_repS}, \isn{gml\_repI}, \isn{gml\_repE}: if
$t[x]$ is a set uniformly, then $\{t \mid x \in a\}$ is a set
containing each $t[y]$, and every member $z$ satisfies $z \seq t[x]$
for some member $x$ of $a$ in an extension. \isn{gml\_ballB},
\isn{gml\_bexB}: a bounded universal (existential) over a set is
decided when its body is decided uniformly, by the bounded rule (and
negation for the existential). \isn{gml\_uniE}: a member of $\suni a$
is a member of some member of $a$, in an extension. \isn{gml\_impI}:
an implication is introduced from a derivation of its conclusion under
its antecedent \emph{when the antecedent is decided}
(\isn{ir\_impI\_bool}), the form of implication introduction
that these proofs use.

\emph{Kuratowski pairs.}  $\kp{x}{y} \ldef \{\{x,x\},\{x,y\}\}$
(\isn{gml\_kp}). It is a set when $x$ and $y$ are
(\isn{gml\_kp\_S}). For sets with $\Delta \vdash \kp{a}{y} \seq
\kp{x}{z}$: $\Delta \vdash a \seq x$ (\isn{gml\_kp\_inj1}) and $\Delta
\vdash y \seq z$ (\isn{gml\_kp\_inj2}). The first: $\{a,a\} \smem
\kp{a}{y}$, so $\{a,a\}$ is a member of $\kp{x}{z}$ by Leibniz's law;
the pair elimination gives $\{a,a\} \seq \{x,x\}$ or $\{a,a\} \seq
\{x,z\}$ (\isn{gml\_pairE}, a disjunction elimination into extended
contexts); in both branches $x$ is a member of the singleton
$\{a,a\}$, so $x \seq a$ (\isn{gml\_sng}). The second: from $\{a,y\}
\smem \kp{x}{z}$, $y \seq x$ or $y \seq z$ (\isn{gml\_kp\_snd\_or});
symmetrically $z \seq a$ or $z \seq y$; with $a \seq x$, each of the
four combinations gives $y \seq z$.

\emph{The definitions.}  With $b$ open in one variable (the family) and
$f$, $x$ set expressions:
\begin{align*}
  \mathrm{row}(b, x) &\ldef \{\kp{x}{y} \mid y \in b\} &
  \mathrm{sig}(a, b) &\ldef \suni\{\mathrm{row}(b[x], x) \mid x \in a\}\\
  \mathrm{uu}(f) &\ldef \suni\suni f &
  \mathrm{tot}(a, f) &\ldef \forall x \smem a.\ \exists y \smem \mathrm{uu}(f).\ \kp{x}{y} \smem f\\
  \mathrm{fun}(a, f) &\ldef \forall x \smem a.\ \forall y, z \smem \mathrm{uu}(f).\
    (\kp{x}{y} \smem f \land \kp{x}{z} \smem f) \to y \seq z\hspace{-6em} &&\\
  \mathrm{pi}(a, b) &\ldef \{f \in \spow(\mathrm{sig}(a, b)) \mid \mathrm{tot}(a,f) \land \mathrm{fun}(a,f)\} &
  \mathrm{lam}(a, t) &\ldef \{\kp{x}{t[x]} \mid x \in a\}\\
  \mathrm{app}(f, x) &\ldef \suni\{y \in \mathrm{uu}(f) \mid \kp{x}{y} \smem f\}
\end{align*}
(\isn{gml\_row}, \isn{gml\_sig}, \isn{gml\_uu}, \isn{gml\_tot} with
\isn{gml\_Fv}, \isn{gml\_fun} with \isn{gml\_Ff} and \isn{gml\_Fg},
\isn{gml\_pi} with \isn{gml\_fn}, \isn{gml\_lam}, \isn{gml\_app}). All
quantifiers are bounded. $\mathrm{uu}(f)$ contains the second
components of the pairs in $f$: if $\kp{x}{y} \smem f$ for sets $x, y,
f$, then $y \smem \mathrm{uu}(f)$, because $\{x,y\} \smem \kp{x}{y}$
and $y \smem \{x,y\}$ (two union introductions, \isn{gml\_uu\_memI}).
Membership in the family's graph: if $\mathrm{Fam}_\Delta(a,b)$, $x$ is
a set member of $a$ and $y \smem b[x]$, then $\kp{x}{y} \smem
\mathrm{sig}(a,b)$ (\isn{gml\_sig\_memI}, by two replacement
introductions and a union introduction); conversely every member $p$ of
$\mathrm{sig}(a,b)$ satisfies $p \seq \kp{x}{y}$ for some set member
$x$ of $a$ and $y \smem b[x]$, in an extension (\isn{gml\_sig\_memE},
by union elimination and two replacement eliminations).

\begin{thm}[Formation; classical]
\label{lem:app-types:piS}
If $\Delta \vdash a \jS$, $b$ is well formed and
$\mathrm{Fam}_\Delta(a, b)$, then $\Delta \vdash \mathrm{pi}(a, b) \jS$.
\thmnames{\isn{gml\_pi\_S}}{}
\end{thm}

\paragraph{Proof.}
\begin{enumerate}
\item $\mathrm{row}(b[x], x)$ is a set for every set member $x$ of $a$:
  replacement, the operation $y \mapsto \kp{x}{y}$ being set-valued by
  pairing (\isn{gml\_row\_S}). So $\mathrm{sig}(a,b)$ is a set, by
  replacement over $a$ (its value set-valued by the family hypothesis
  and this step) and union (\isn{gml\_sig\_S}).
\item $\spow(\mathrm{sig}(a, b))$ is a set (\isn{gs\_pow\_S}).
\item The separation condition is decided at every set $g$
  (\isn{gml\_fn\_B}, \isn{gml\_pidec}). $\mathrm{tot}(a, g)$ is a
  bounded universal over $a$ of a bounded existential over the set
  $\mathrm{uu}(g)$ of the atom $\kp{x}{y} \smem g$, which is decided by
  the membership gate; \isn{gml\_bexB} and \isn{gml\_ballB} lift the
  decision through the two quantifiers. $\mathrm{fun}(a, g)$ is three
  bounded universals of an implication whose antecedent is a
  conjunction of two decided membership atoms (the second decided
  under the first) and whose conclusion is a decided equation between
  sets: the implication is decided (\isn{ir\_impTI},
  \isn{gs\_and\_TB}, \isn{gs\_eqTI}), and the bounded rule lifts the
  decision. The conjunction of the two is decided under the first
  conjunct.
\item Separation at steps~2 and~3 (\isn{gml\_sepS}).
\end{enumerate}

\begin{thm}[Introduction; classical]
\label{lem:app-types:lam}
If $\Delta \vdash a \jS$, $b$ and $t$ are well formed,
$\mathrm{Fam}_\Delta(a,b)$, and $\Delta' \vdash t[x] \smem b[x]$ at
every well-formed $\Delta' \extd \Delta$ and every set $x$ with $\Delta'
\vdash x \smem a$, then $\Delta \vdash \mathrm{lam}(a, t) \smem
\mathrm{pi}(a, b)$.
\thmnames{\isn{gml\_lam\_mem}}{}
\end{thm}

\paragraph{Proof.}  The facts of steps~1--8 are the five conclusions
of \isn{gml\_lam\_facts} and its internal lemmas.
\begin{enumerate}
\item $t[x]$ is a set at every member $x$, by \isn{gs\_memS} from the
  body hypothesis and the family hypothesis.
\item $\mathrm{lam}(a,t)$ is a set: replacement, the operation $x
  \mapsto \kp{x}{t[x]}$ being set-valued by step~1 and pairing.
\item $\kp{x}{t[x]} \smem \mathrm{lam}(a,t)$ for every set member $x$
  of $a$, in every extension (replacement introduction).
\item Every member $z$ of $\mathrm{lam}(a,t)$ satisfies $z \seq
  \kp{x}{t[x]}$ for a set member $x$ of $a$, in an extension
  (replacement elimination).
\item \emph{Values.}  If $x$ is a set member of $a$, $w$ a set, and
  $\kp{x}{w} \smem \mathrm{lam}(a,t)$, then $w \seq t[x]$. By step~4,
  $\kp{x}{w} \seq \kp{x_1}{t[x_1]}$ for some member $x_1$; injectivity
  gives $x \seq x_1$ and $w \seq t[x_1]$; Leibniz's law for the open
  expression $t$ (\isn{gml\_leib\_eq}) gives $t[x_1] \seq t[x]$;
  transitivity closes.
\item $\mathrm{lam}(a,t) \subseteq \mathrm{sig}(a,b)$: for a set member
  $z$ of $\mathrm{lam}(a,t)$, step~4 gives $z \seq \kp{x}{t[x]}$, and
  $\kp{x}{t[x]} \smem \mathrm{sig}(a,b)$ by \isn{gml\_sig\_memI} with
  the body hypothesis at $x$; Leibniz's law moves the membership to
  $z$. The subset formula is introduced by \isn{gs\_subI}.
\item $\mathrm{tot}(a, \mathrm{lam}(a,t))$: for a member $x$ of $a$,
  the witness $t[x]$ lies in $\mathrm{uu}(\mathrm{lam}(a,t))$ by
  \isn{gml\_uu\_memI} at step~3, and $\kp{x}{t[x]} \smem
  \mathrm{lam}(a,t)$ by step~3; bounded existential introduction, then
  bounded universal introduction.
\item $\mathrm{fun}(a, \mathrm{lam}(a,t))$: for $x \smem a$ and $y, z
  \smem \mathrm{uu}(\mathrm{lam}(a,t))$, the implication
  $(\kp{x}{y} \smem \mathrm{lam}(a,t) \land \kp{x}{z} \smem
  \mathrm{lam}(a,t)) \to y \seq z$ is introduced by \isn{gml\_impI}.
  The antecedent is decided (two membership gates and
  \isn{gs\_and\_TB}); under it, step~5 gives $y \seq t[x]$ and $z \seq
  t[x]$, and symmetry and transitivity give $y \seq z$.
\item $\mathrm{lam}(a,t) \smem \spow(\mathrm{sig}(a,b))$ by steps~2
  and~6 (\isn{gs\_pow\_memI}); the separation condition holds by
  steps~7 and~8 (conjunction introduction), and is decided by
  \cref{lem:app-types:piS}, step~3; separation introduction
  (\isn{gml\_sepI}) closes.
\end{enumerate}

\begin{lem}[Application at a functional graph; classical]
\label{lem:app-types:appval}
If $f$ and $x$ are sets, $\Delta \vdash \mathrm{fun}(a, f)$, $\Delta
\vdash x \smem a$, $\Delta \vdash y \smem \mathrm{uu}(f)$ and $\Delta
\vdash \kp{x}{y} \smem f$, then $\Delta \vdash \mathrm{app}(f, x) \seq
y$.
\thmnames{\isn{gml\_app\_val}}{}
\end{lem}

\paragraph{Proof.}  Let $S = \{v \in \mathrm{uu}(f) \mid \kp{x}{v}
\smem f\}$, so that $\mathrm{app}(f,x) = \suni S$.
\begin{enumerate}
\item $S$ is a set: separation over the set $\mathrm{uu}(f)$ at a
  condition decided by the membership gate. So $\suni S$ is a set.
\item \emph{Functionality at $x$}: for every set $w \smem \mathrm{uu}(f)$
  with $\kp{x}{w} \smem f$ in an extension, $y \seq w$. This is
  $\mathrm{fun}(a,f)$ instantiated by bounded universal elimination at
  $x$, $y$ and $w$, followed by modus ponens with the conjunction of
  the two memberships.
\item \emph{Extensionality.}  By \isn{gs\_wpI\_all} it suffices to show,
  at every well-formed extension and every set $z$, that $z \smem \suni
  S \leftrightarrow z \smem y$. Both sides are decided by the
  membership gate, so the biconditional is introduced from the two
  implications under decided antecedents (\isn{gs\_iffI}).
  \begin{enumerate}
  \item From $z \smem \suni S$: union elimination gives a set $v \smem
    S$ with $z \smem v$; separation elimination gives $v \smem
    \mathrm{uu}(f)$ and $\kp{x}{v} \smem f$; step~2 gives $y \seq v$;
    Leibniz's law gives $z \smem y$.
  \item From $z \smem y$: $y \smem S$ by separation introduction (the
    hypotheses $y \smem \mathrm{uu}(f)$ and $\kp{x}{y} \smem f$), so $z
    \smem \suni S$ by union introduction.
  \end{enumerate}
\item The extensionality rule \isn{gs\_ext} at steps~1 and~3.
\end{enumerate}

\begin{thm}[Elimination; classical]
\label{lem:app-types:app}
If $\Delta \vdash a \jS$, $b$ is well formed, $\mathrm{Fam}_\Delta(a,b)$,
$\Delta \vdash f \smem \mathrm{pi}(a, b)$, $\Delta \vdash x \jS$ and
$\Delta \vdash x \smem a$, then $\Delta \vdash \mathrm{app}(f, x) \smem
b[x]$.
\thmnames{\isn{gml\_app\_mem}}{}
\end{thm}

\paragraph{Proof.}
\begin{enumerate}
\item From the membership in the product (\isn{gml\_pi\_memD}): $f$ is a
  set (\isn{gs\_memS} with \cref{lem:app-types:piS}); separation
  elimination gives $f \smem \spow(\mathrm{sig}(a,b))$ and the
  condition; the power-set elimination gives $f \subseteq
  \mathrm{sig}(a,b)$, and conjunction elimination gives
  $\mathrm{tot}(a,f)$ and $\mathrm{fun}(a,f)$.
\item $\mathrm{tot}(a,f)$ at $x$ (bounded universal elimination) gives
  $\exists y \smem \mathrm{uu}(f).\ \kp{x}{y} \smem f$; bounded
  existential elimination (\isn{gml\_bexE}) fixes, in an extension
  $\Delta_1$, a set $y \smem \mathrm{uu}(f)$ with $\kp{x}{y} \smem f$.
  The goal is proved in $\Delta_1$.
\item $\kp{x}{y} \smem \mathrm{sig}(a,b)$, from $f \subseteq
  \mathrm{sig}(a,b)$ (\isn{gs\_subD}).
\item $y \smem b[x]$. \isn{gml\_sig\_memE} at step~3 gives, in an
  extension, $\kp{x}{y} \seq \kp{x_1}{y_1}$ with $x_1 \smem a$ and $y_1
  \smem b[x_1]$. Injectivity gives $x \seq x_1$ and $y \seq y_1$;
  Leibniz's law on membership gives $y \smem b[x_1]$, and Leibniz's law
  for the open family (\isn{gml\_leib\_mem}) gives $y \smem b[x]$.
\item $\mathrm{app}(f, x) \seq y$, by \cref{lem:app-types:appval} with
  $\mathrm{fun}(a,f)$ from step~1 and the facts of step~2.
\item Leibniz's law on membership (\isn{gs\_mem\_eqL}) at steps~4
  and~5.
\end{enumerate}

\begin{thm}[Computation; classical]
\label{lem:app-types:beta}
Under the hypotheses of \cref{lem:app-types:lam}, for every set $x$
with $\Delta \vdash x \smem a$: $\Delta \vdash \mathrm{app}(\mathrm{lam}(a,
t), x) \seq t[x]$.
\thmnames{\isn{gml\_beta\_eq}}{}
\end{thm}

\paragraph{Proof.}  By \cref{lem:app-types:lam}, steps~2 and~8,
$\mathrm{lam}(a,t)$ is a set and functional on $a$. $t[x]$ is a set
(step~1 there). $\kp{x}{t[x]} \smem \mathrm{lam}(a,t)$ (step~3 there),
so $t[x] \smem \mathrm{uu}(\mathrm{lam}(a,t))$ by \isn{gml\_uu\_memI}.
\Cref{lem:app-types:appval} at $f := \mathrm{lam}(a,t)$ and $y := t[x]$
closes.

\paragraph{The congruences and $\eta$.}  \isn{gml\_pi\_cong} (equal
domains and pointwise equal families give equal products),
\isn{gml\_lam\_cong} (the $\xi$ rule), \isn{gml\_eta} and
\isn{gml\_app\_cong} complete the locale \isn{gml\_api}. The $\xi$
rule and $\eta$ use extensionality of the product (\isn{gml\_funext}:
two members of a product with equal values at every member of the
domain are equal, via \isn{gml\_funext\_sub}), with the computation
rule (\cref{lem:app-types:beta}) supplying the values. Product
congruence is set extensionality between the two products: a member of
one is a member of the other (\isn{gml\_pi\_transfer}, which shows that
the member is a subset of the second product's graph set through \isn{gml\_sig\_memE} and
\isn{gml\_sig\_memI}, transports totality and functionality along the
equal domains by \isn{gml\_ball\_transfer}, and re-applies the
separation). Application congruence is Leibniz's law in each argument,
with no extensionality.

\paragraph{The other formers (sketch).}
\begin{itemize}
\item \emph{Dependent sums} (GML\_Sg): the set is $\mathrm{sig}(a,b)$.
  The projections are descriptions, $\mathrm{fst}(p) = \suni\{x \in
  \suni p \mid \{x,x\} \smem p\}$ and $\mathrm{snd}(p) = \suni\{y \in
  \suni p \mid \kp{\mathrm{fst}(p)}{y} \seq p\}$ (\isn{gml\_fst},
  \isn{gml\_snd}), and $\mathsf{split}_C(d,c)$ is $d$ instantiated at
  the two projections of $c$. The computation rule is
  \isn{gml\_split\_beta}, the typing rule \isn{gml\_split\_mem}.
\item \emph{Binary sums} (GML\_Pl): tagged pairs, tag $\semp$ on the
  left and $\{\semp,\semp\}$ on the right, the sum the union of the two
  tagged images (\isn{gml\_plus}). Case analysis (\isn{gml\_case}) is
  a \emph{lazy conditional} (\isn{gml\_ite}, GML\_Ite) on the decided
  test $\mathrm{fst}(c) \seq \semp$, with the branch instantiated at
  $\mathrm{snd}(c)$: $\mathrm{ite}(\varphi, A, B) = \suni\{\mathrm{Br}(\varphi,
  A), \mathrm{Br}(\neg\varphi, B)\}$ with $\mathrm{Br}(\varphi, A) =
  \suni\{A \mid z \in \{z \in \{\semp,\semp\} \mid \varphi\}\}$, a
  replacement over a guard set that is empty when $\varphi$ fails, so
  the branch not taken need not be a set.
\item \emph{Identity} (GML\_Id): $\{z \in \{\semp,\semp\} \mid a \seq
  b\}$, separation at a decided equation; $\refl$ is $\semp$.
  Reflection and uniqueness of identity proofs are \isn{gml\_id\_refl}
  and \isn{gml\_id\_uip}.
\item \emph{Finite types} (GML\_Fin): von Neumann numerals by HOL
  recursion on $k$. Their distinctness, $\neg(\bar m \seq \bar m')$ for
  $m \neq m'$ (\isn{gml\_vn\_ne}), is a derivation in the set calculus:
  by cases on $m < m'$ or $m' < m$, membership of the smaller numeral in
  the larger (\isn{gml\_vn\_mem}, by HOL induction on the larger) and
  Leibniz's law under the equation give a numeral that is a member of
  itself, which irreflexivity (\isn{gml\_vn\_irr}) refutes by
  contraposition (\isn{gs\_contrapos}). The eliminator is the iterated lazy conditional
  on the decided tests $c \seq \bar m$ (\isn{gml\_fr}).
\item \emph{Natural numbers} (GML\_N, GML\_NRec): $\NT$ is the
  separation of $\somega$ at the condition ``member of every inductive
  member of $\spow(\somega)$'' (\isn{gml\_inN}, \isn{gml\_N}), a bounded
  universal over the power set, decided by the bounded rule. The
  recursor is a description: for a family $F$, a base $z$ and a step
  $G$, the relation $R(F,z,G)$ is the separation of $\mathrm{sig}(\NT,
  F)$ at ``member of every subset of $\mathrm{sig}(\NT, F)$ that
  contains $\kp{\semp}{z}$ and is closed under the step''
  (\isn{gml\_R}). $R$ is a member of the product over $\NT$
  (\isn{gml\_R\_pi}): its totality (\isn{gml\_R\_ex}) and its
  functionality (\isn{gml\_R\_un}) are each proved by the induction
  principle of $\NT$ at a decided open property (\isn{gml\_N\_ind}), and
  the recursor is the application $\mathrm{app}(R, n)$ (\isn{gml\_rec});
  the computation rules (\isn{gml\_rec\_zero}, \isn{gml\_rec\_suc}) are
  \cref{lem:app-types:appval} at the pairs that the closure conditions
  put in $R$. The open-family form used by the instance,
  \isn{gml\_ttrec}, wraps the motive and the step as $\lambda$-graphs
  over $\NT$ (\isn{gml\_ttrec\_mem}, \isn{gml\_ttrec\_zero},
  \isn{gml\_ttrec\_suc}).
\end{itemize}

\paragraph{What the reading is.}  The reading at sets is an
interpretation of the rule table in the set calculus, in the sense of
\cref{lem:app-types:judg}. It is not a model in the usual sense of
type-theoretic semantics. Each judgment is read at single closing
substitutions, uniformly over all well-formed target contexts that
extend the base context. An equality judgment is read as a set
equation that the set calculus derives. Application, the projections
behind split, case and the recursor are descriptions, unions of
separated sets, that the set calculus's head steps do not reduce; the
reading computes no value.

\subsection{Consistency at sets}
\label{sec:app-types:con}

\paragraph{The closed reading.}  \isn{gml\_interp\_El\_closed} and
\isn{gml\_interp\_ElEq\_closed} (in \isn{gml\_fall}): if $\Mc$ derives
$\Jel{[]}{a}{A}$, then at every well-formed $\Delta \extd \mathit{Base}$,
$\Delta \vdash \llbracket A\rrbracket \jS$ and $\Delta \vdash
\llbracket a\rrbracket \smem \llbracket A\rrbracket$; if $\Mc$ derives
$\Jeleq{[]}{a}{b}{A}$, then $\Delta \vdash \llbracket a\rrbracket \seq
\llbracket b\rrbracket$. The proof: \isn{gml\_interp} gives the
semantic judgment; $\mathrm{ok}(\Delta, v, [])$ holds for the identity
substitution $v$ (\isn{gml\_ok\_closed}: the empty context is
satisfied by every substitution); the definition of the semantic
judgment at that substitution, with $v{\downarrow}t = t$, gives the
claim. \isn{gml\_interp\_fin\_El\_closed} and
\isn{gml\_interp\_fin\_ElEq\_closed} are the same in \isn{gml\_ffall}
for $\Mfin$.

\begin{thm}[The reduction; classical]
\label{lem:app-types:reduce}
This is \cref{thm:ts-reduce}.
\isastmt{gml-fin0-ent}
\isastmt{gml-01-ent}
\thmnames{\isn{gml\_fin0\_ent}, \isn{gml\_01\_ent}}{}
\end{thm}

\paragraph{Proof of \isn{gml\_fin0\_ent}.}  Let $\PInf \in p$ and let
$\Mc$ derive $\Jel{[]}{c}{\Fin{0}}$.
\begin{enumerate}
\item Interpret \isn{gml\_nat} at the set calculus at $p$
  (\cref{lem:app-types:inst}, second form).
\item The closed reading at $\Delta = \emptyset$ (well formed; the base
  context is empty) gives $\emptyset \vdash_p \llbracket c\rrbracket
  \smem \llbracket \Fin{0}\rrbracket$, a derivation in the set calculus
  at $p$ (written $\vdash_p$).
\item $\llbracket \Fin{0}\rrbracket$ is the numeral $0$, the empty set
  $\semp$ (\isn{gml\_vn}).
\item $\emptyset \vdash_p \llbracket c\rrbracket \jS$ by
  \isn{gs\_memS}, since $\semp$ is a set.
\item The empty set's rule gives $\emptyset \vdash_p \neg(\llbracket
  c\rrbracket \smem \semp)$, and negation elimination gives $\emptyset
  \vdash_p 0 = 1$ (\isn{gml\_emp\_absurd}).
\end{enumerate}

\paragraph{Proof of \isn{gml\_01\_ent}.}  Steps~1 and~2 as above give
$\emptyset \vdash_p \llbracket 0\rrbracket \seq \llbracket
\Sx\,0\rrbracket$, that is $\semp \seq \suni\{\semp, \{\semp,\semp\}\}$;
symmetry gives $\suni\{\semp,\{\semp,\semp\}\} \seq \semp$.
\isn{gml\_suc\_ne0} closes: $\semp \smem \suni\{\semp,\{\semp,\semp\}\}$
(\isn{gml\_suc\_memI2}), so $\semp \smem \semp$ by Leibniz's law, and
\isn{gml\_emp\_absurd} gives $0 = 1$. In both proofs the derivation
lives in the set calculus at $p$; at $p = \{\PInf\}$ it is a derivation
in \gminus.

\begin{thm}[Consistency under the fixed-point hypothesis and under the class hypothesis; classical]
\label{lem:app-types:con}
These are \cref{thm:ts-con,thm:ts-con-cm}.
\isastmt{gml-sets-consistent}
\isastmt{gml-sets-consistent-cm}
\thmnames{\isn{gml\_sets\_consistent}, \isn{gml\_sets\_consistent\_cm}}{}
\end{thm}

\paragraph{Proof.}  Under the hypothesis \isn{gz\_fpmodel} (printed in
Appendix~\ref{sec:app-hyp}), the set calculus at every tag set does not
derive $0 = 1$ from no hypotheses (\isn{gz\_fpmodel.gzf\_sound\_A}, the
soundness theorem of the set calculus for the determinate fixed-point
reading, transcribed in Appendix~\ref{sec:app-sets}). At the tag set
$\{\PInf\}$ this contradicts \cref{lem:app-types:reduce}. The class
form replaces the soundness theorem by \isn{gzcm\_model2.gzcm\_sound2},
which is \isn{gzf\_sound\_A} at the fixed-point model that the class
hypothesis yields (\isn{gzcm\_fpmodel}). The soundness theorem covers
every rule of the set calculus, set-level totality included; only the
reduction avoids that tag.

\begin{thm}[Consistency relative to \gminus; classical]
\label{lem:app-types:rel}
This is \cref{thm:ts-con-rel}.
\isastmt{gml-sets-rel-consistent}
\thmnames{\isn{gml\_sets\_rel\_consistent}}{}
\end{thm}

\noindent
The proof is \cref{lem:app-types:reduce} at $p = \{\PInf\}$,
contraposed. No model hypothesis enters.

\begin{thm}[Consistency without the natural numbers; classical]
\label{lem:app-types:fin}
This is \cref{thm:ts-fin}.
\isastmt{gml-sets-fin-consistent}
\isastmt{gml-sets-fin-neq}
\thmnames{\isn{gml\_sets\_fin\_consistent}, \isn{gml\_sets\_fin\_neq}}{}
\end{thm}

\paragraph{Proof.}  \isn{gml\_fin\_fin0\_ent} is the first reduction for
$\Mfin$, at \emph{every} tag set $p$ (\cref{lem:app-types:inst}, first
form, uses no infinity): a derivation of $\Jel{[]}{c}{\Fin{0}}$ in
$\Mfin$ gives $\emptyset \vdash_p 0 = 1$. \isn{gml\_fin\_neq\_ent} is
the same for the equation $\FinEl{2}{0} = \FinEl{2}{1}$: the closed
reading gives the set equation between the numerals $0$ and $1$, and
\isn{gml\_vn\_ne} refutes it. At $p = \emptyset$, which does not
contain $\PInf$, \isn{gzf\_fin\_consistent} says that the set calculus
does not derive $0 = 1$; it is soundness for the hereditarily finite
model \isn{hf\_model\_core}, a HOL instance with no hypothesis. The
positive control \isn{gml\_sets\_fin\_eq} is reflexivity at the finite
introduction rule.

\paragraph{One universe: the translation.}  The calculus $\Mu$ has its
own syntax. The locale \isn{gml\_ufsig} adds to \isn{gml\_fsig} a
term $g_U$ and defines the translation $\trT{\tau,u}{A}$
(\isn{gml\_ucT}) with the universe as the separate argument $u$,
lifted together with $\tau$ under each binder: $\trT{\tau,u}{\UT} = u$,
$\trT{\tau,u}{\TdT{a}} = \trO{\tau,u}{a}$, and each code is translated
to the same set expression as the type it decodes to
(\isn{gml\_u\_code\_dec}), so every decoding equation is read as
reflexivity. A closing substitution never touches the universe; the
generic layer is instantiated with $u = g_U$ (\isn{gmuJ}), and the
hypotheses about $g_U$ sit in the base context, which every target
context extends. The universe locale \isn{gml\_fu} assumes that $g_U$
is a set and that it is closed under each former, in closing form: if
$a \smem g_U$ and $b[x] \smem g_U$ at every set member $x$ of $a$ in
every extension, then $g_\Pi(a, b) \smem g_U$; likewise for $\Sigma$,
$+$, identity (with $x, y \smem a$) and the finite types
(\isn{gml\_a\_u\_pi}, \ldots, \isn{gml\_a\_u\_fin}); \isn{gml\_fu\_nat}
adds $g_{\NT} \smem g_U$.

\paragraph{One universe: the instance.}  In \isn{gml\_nat}, $g_U$ is
the set variable $v_0$ and the base context is
\[
  \mathit{Base}_0 = \{\, v_0 \jS,\ \Univ(v_0) \,\}
\]
(\isn{gml\_uB0}). $\Univ$ (\isn{gml\_Univ0}) is the conjunction of
the bounded clause list \isn{gml\_Univ} (transitive; closed under
pairing, power set, union, and replacement along relation sets with
values in $u$), the clause \isn{gml\_uE0} (some member of $u$ has no
member) and the infinity clause \isn{gml\_uInf} (some member of $u$ is
inductive). All three are pure membership formulas in $v_0$
(\isn{gml\_Univ0\_pure}). The closure assumptions of \isn{gml\_fu} are
derivations in the set calculus from the base context
(\isn{gml\_ui\_pi}, \ldots, \isn{gml\_ui\_nat}, from the closure
theorems \isn{gml\_unv\_pi}, \isn{gml\_unv\_sig}, \isn{gml\_unv\_plus},
\isn{gml\_unv\_id}, \isn{gml\_c\_vn} and \isn{gml\_unv\_N}; the first
of these and the clause list are in GMU\_D0, the others in GMU\_Close).
For the product, for instance, \isn{gml\_unv\_pi} puts each row and
the set of rows in $u$ by the replacement clause, $\mathrm{sig}(a,b)$ by
the union clause, and $\spow(\mathrm{sig}(a,b))$ and
$\spow(\spow(\mathrm{sig}(a,b)))$ by the power-set clause; since
$\mathrm{pi}(a,b) \subseteq \spow(\mathrm{sig}(a,b))$, the product is a
member of $\spow(\spow(\mathrm{sig}(a,b)))$, and transitivity of $u$
puts it in $u$. The sublocale \isn{gmlUI} (of
\isn{gml\_nat} into the universe bundle \isn{gml\_ufall}) and
\isn{gml\_usound} give the closed reading \isn{gml\_usets\_El\_closed}
at every well-formed $\Delta \extd \mathit{Base}_0$. For $\Mufin$,
\isn{gmlUFI} works in \isn{gml\_pib} with $\mathit{Base}_F = \{v_0
\jS, \Univ_F(v_0)\}$ (\isn{gml\_uBF}), $\Univ_F$ the formula without
the infinity clause (\isn{gml\_UnivF}).

\begin{thm}[Consistency with one universe, under a model hypothesis; classical]
\label{lem:app-types:ucon}
This is \cref{thm:ts-univ}. The hypothesis
\isn{gzf\_frm.gml\_psat}~\isn{mem}~$\eta$~\isn{gml\_uZ}~True says that
the universe formula, read at the environment $\eta$ of the model, is
true in Tarski's sense for the model's membership; \isn{gml\_uZ} is
$\Univ(v_0)$ at the set calculus's constructors, and \isn{gml\_uZF}
is $\Univ_F(v_0)$.
\isastmt{gml-u-consistent}
\isastmt{gml-u-fin-consistent}
\thmnames{\isn{gml\_u\_consistent}, \isn{gml\_u\_fin\_consistent}}{}
\end{thm}

\paragraph{Proof of \isn{gml\_u\_consistent}.}
\begin{enumerate}
\item \emph{Reduction} (\isn{gml\_u\_fin0\_ent}, \isn{gml\_u\_01\_ent}):
  if $\Mu$ derives $\Jel{[]}{c}{\Fin{0}}$ (resp.\ $0 = \Sx\,0 : \NT$),
  then the set calculus at $\{\PInf\}$ derives $0 = 1$ from the two
  hypotheses $v_0 \jS$ and \isn{gml\_uZ}. The proof is that of
  \cref{lem:app-types:reduce}, with the closed reading at $\Delta =
  \mathit{Base}_0$ (well formed, \isn{gml\_uB0\_W}) in place of
  $\emptyset$.
\item \emph{Soundness at an environment} (\isn{gml\_u\_ctx\_consistent},
  in \isn{gzf\_evalA}): if the formula $F$ is Tarski-true at $\eta$,
  then the semantic judgment \isn{gzJW} of the model does not hold for
  $0 = 1$ from $\{v_0 \jS, F\}$. Suppose it did. Let $\rho$ send each
  variable $i$ to the set value of $\eta(i)$. The hypothesis $v_0 \jS$
  is true at $\rho$ by the evaluation's clause for sethood; $F$ is
  true at $\rho$ because Tarskian truth of a pure formula agrees with
  the model's evaluation (\isn{gml\_psat\_eval}). The elimination
  \isn{gzJW\_D} at the identity substitution then makes $0 = \Sx\,0$
  true at $\rho$, while the evaluation gives it the value False;
  uniqueness of values (\isn{gzv\_unique}) is contradicted.
\item \emph{Soundness of the set calculus for the open judgment}
  (\isn{gzf\_ent\_gzJW\_A}, in \isn{gz\_fpmodel}): every derivation from
  a context at any tag set gives the semantic judgment \isn{gzJW}.
  With step~2 this is \isn{gml\_u\_no01}: under the universe
  hypothesis, the set calculus does not derive $0 = 1$ from
  $\mathit{Base}_0$.
\item Steps~1 and~3 contradict each other.
\end{enumerate}
The form without $\NT$ runs the same steps with \isn{gml\_u\_fin\_fin0\_ent}
(at every tag set, in \isn{gml\_pib}), the core model
\isn{gz\_fpmodel\_core} and its soundness at the tag set $\emptyset$
(\isn{gzf\_ent\_gzJW\_fin\_A}), giving \isn{gml\_u\_fin\_no01}. Unlike
\cref{lem:app-types:fin}, this form is conditional: the universe
hypothesis is on an element of the model, and no HOL instance of it is
known; the hereditarily finite instance of the core model has no such
element, an observation about the formula and not a HOL theorem
(\cref{sec:tsets:univ}). \isn{gml\_psat\_unique} and \isn{gml\_uZ\_psat\_total} say only
that the formulas have exactly one truth value at every environment.

\subsection{The erasure into Smith's rules (structured sketch)}
\label{sec:app-types:smith}

The comparison of \cref{thm:tc-smith} is proved by a second semantic
layer, the theory GMS\_Gen, which reads the source calculi in an
abstract target calculus. It is not an instance of the generic layer
of Appendix~\ref{sec:app-types:gen}: GMS\_Gen imports no set
interface, and it shares with the reading at sets only the rule
locales and their rule induction (\cref{lem:app-types:sound}). It is
a syntactic reading by pairs of target substitutions; the reading at
sets uses single closings. The forward direction of
\cref{thm:tc-smitha} uses the same layer, with $\TTa$ as the target
(GMS\_AGen).

\paragraph{The abstract target.}  The locale \isn{gms\_tgt} fixes the
target's five judgments, context validity $\mathrm{Ok}(\Delta)$ and
$\Delta \vdash X$, $\Delta \vdash X = Y$, $\Delta \vdash x : X$,
$\Delta \vdash x = y : X$ (\isn{sC}, \isn{sT}, \isn{sTE}, \isn{sE},
\isn{sEE}), a context extension $X.\Delta$ and an empty context, and a
substitution action with variables. It assumes: the substitution
algebra (variables, identity, composition); validity of the empty
context and of an extension by a type; the variable rule; weakening by
one assumption for each judgment form (\isn{s\_wkT}, \ldots,
\isn{s\_wkEE}); the equality rules, conversion, and substitution of an
element (and of equal elements) for the last variable of a type
(\isn{s\_subTy}, \isn{s\_subTyEq}). Element rules carry the premise
that the conclusion's type is a type, as in Smith's convention. The
locale \isn{gms\_psig} adds the source's substitution operations and an
\emph{erasure} $\er{\cdot}$ into the target that commutes with
substitution (\isn{e\_subT}, \isn{e\_subO}, \isn{e\_var}).

\paragraph{The readings.}  Write $\llparenthesis A\rrparenthesis_\tau$
for the target substitution $\tau$ applied to $\er{A}$ (\isn{gms\_dT},
\isn{gms\_dO}), and $\tau^{\Uparrow}$ for the lift of a target
substitution under a binder (\isn{gms\_sup}). A pair of target substitutions is \emph{equal at
$\Gamma$ over $\Delta$}, $\mathrm{MEq}(\Delta, \tau, \tau', \Gamma)$
(\isn{gms\_MEq}, \isn{gms\_MS}), when $\mathrm{Ok}(\Delta)$ and, for
$\Gamma = A_0, A_1, \ldots$ and every $i$, writing $\tau_i =
\tau(i+1+\cdot)$: both $\llparenthesis A_i\rrparenthesis_{\tau_i}$ and
$\llparenthesis A_i\rrparenthesis_{\tau'_i}$ are types over $\Delta$,
$\tau(i)$ and $\tau'(i)$ are elements of them, and $\tau(i) = \tau'(i)$
at both. The readings (\isn{gms\_iTy}, \ldots, \isn{gms\_iMor})
quantify over all such pairs:
\begin{align*}
  \mathit{iTy}(\Gamma, A) &\iff \Delta \vdash \llparenthesis A\rrparenthesis_\tau
    \text{ and } \Delta \vdash \llparenthesis A\rrparenthesis_\tau = \llparenthesis A\rrparenthesis_{\tau'},\\
  \mathit{iTyEq}(\Gamma, A, B) &\iff \mathit{iTy}(\Gamma,A),\ \mathit{iTy}(\Gamma,B),
    \text{ and } \Delta \vdash \llparenthesis A\rrparenthesis_\tau = \llparenthesis B\rrparenthesis_{\tau'},\\
  \mathit{iEl}(\Gamma, a, A) &\iff \mathit{iTy}(\Gamma, A),\
    \Delta \vdash \llparenthesis a\rrparenthesis_\tau : \llparenthesis A\rrparenthesis_\tau
    \text{ and } \Delta \vdash \llparenthesis a\rrparenthesis_\tau = \llparenthesis a\rrparenthesis_{\tau'} : \llparenthesis A\rrparenthesis_\tau,\\
  \mathit{iElEq}(\Gamma, a, b, A) &\iff \mathit{iEl}(\Gamma,a,A),\ \mathit{iEl}(\Gamma,b,A),
    \text{ and } \Delta \vdash \llparenthesis a\rrparenthesis_\tau = \llparenthesis b\rrparenthesis_{\tau'} : \llparenthesis A\rrparenthesis_\tau,\\
  \mathit{iMor}(\Delta_0, \sigma, \Gamma) &\iff \text{every pair equal at } \Delta_0
    \text{ is sent by } \sigma \text{ to a pair equal at } \Gamma,
\end{align*}
where in the first four lines $\mathrm{MEq}(\Delta, \tau, \tau',
\Gamma)$ is assumed. The pairs form a partial equivalence relation
(\isn{gms\_MEq\_sym}, \isn{gms\_MEq\_refl1}, \isn{gms\_MEq\_refl2}), and
move under a binder: from $\mathrm{MEq}(\Theta, \rho, \rho', \Gamma)$ and
$\mathit{iTy}(\Gamma, A)$, the lifted pair is equal at $A, \Gamma$ over
$\llparenthesis A\rrparenthesis_\rho.\Theta$ (\isn{gms\_MEq\_up}, by the
target's variable rule, weakening and conversion). The general rules
hold for the readings (GMS\_Gen); the formers' rules are proved in
former locales \isn{gms\_xpi}, \ldots, \isn{gms\_xnat} (GMS\_Form) and
the universe's in \isn{gms\_xu} (GMS\_FU).

\paragraph{A representative former case.}  The locale \isn{gms\_xpi}
assumes that the erasure sends $\PiT{A}{B}$ to the target's
$\Pi(\er{A}, \er{B})$, $\lambda_A b$ to $\lambda\,\er{b}$ (the domain
annotation dropped) and application to application, and that the
target has the rules of $\Pi$ in Smith's form; for instance
\isn{s\_appE}: from $\Delta \vdash w : \Pi(X, Y)$, $\Delta \vdash x : X$
and $\Delta \vdash Y[x]$, infer $\Delta \vdash w\,x : Y[x]$; and
\isn{s\_beta}: from $\Delta \vdash x : X$, $X.\Delta \vdash y : Y$ and
$\Delta \vdash Y[x]$, infer $\Delta \vdash (\lambda y)\,x = y[x] :
Y[x]$. The application rule of the source holds for the readings
(\isn{gms\_i\_appE}): from $\mathit{iTy}(A::\Gamma, B)$,
$\mathit{iEl}(\Gamma, f, \PiT{A}{B})$ and $\mathit{iEl}(\Gamma, a, A)$,
infer $\mathit{iEl}(\Gamma, f\,a, B[a])$.
\begin{enumerate}
\item $\mathit{iTy}(\Gamma, B[a])$ by the reading of instantiation
  (\isn{gms\_i\_instTy}, a general rule). Fix a pair with
  $\mathrm{MEq}(\Delta, \tau, \tau', \Gamma)$; then $\Delta \vdash
  \llparenthesis B[a]\rrparenthesis_\tau$.
\item From the reading of $f$: $\Delta \vdash \llparenthesis
  f\rrparenthesis_\tau : \Pi(\llparenthesis A\rrparenthesis_\tau,
  \llparenthesis B\rrparenthesis_{\tau^{\Uparrow}})$, and the equation
  $\llparenthesis f\rrparenthesis_\tau = \llparenthesis
  f\rrparenthesis_{\tau'}$ at that type; the erasure and the
  substitution action commute with $\Pi$ (\isn{gms\_dT\_Pi}).
\item \isn{s\_appE} at step~2, the reading of $a$ at $\tau$, and step~1
  gives $\Delta \vdash \llparenthesis f\,a\rrparenthesis_\tau :
  \llparenthesis B[a]\rrparenthesis_\tau$, since $\llparenthesis
  B\rrparenthesis_{\tau^{\Uparrow}}[\llparenthesis a\rrparenthesis_\tau] =
  \llparenthesis B[a]\rrparenthesis_\tau$ (\isn{gms\_dT\_inst}).
\item \isn{s\_appEq} at the two equations gives the equation of
  $\llparenthesis f\,a\rrparenthesis_\tau$ and $\llparenthesis
  f\,a\rrparenthesis_{\tau'}$.
\end{enumerate}
The $\beta$ rule (\isn{gms\_i\_beta}) adds one step: \isn{s\_beta},
at the reading of $a$ at $\tau$ and the reading of $b$ at the first
component of the lifted pair of $(\tau, \tau')$ (\isn{gms\_MEq\_up}),
gives $\llparenthesis (\lambda_A b)\,a\rrparenthesis_\tau =
\llparenthesis b[a]\rrparenthesis_\tau$, and target transitivity with
the reading of $b[a]$ across $(\tau, \tau')$ gives the required
equation from $\tau$ to $\tau'$.

\paragraph{The target instance.}  \isn{gms\_smith\_tgt} shows that the
explicit transcription $\TTs$ at either universe flag meets
\isn{gms\_tgt}: each assumption is a rule of the transcription
(\isn{gms\_sd\_ctxNil}, \isn{gms\_sd\_ctxExt}, the assumption rule, the
equality and conversion rules, \isn{gms\_sd\_subTy},
\isn{gms\_sd\_subTyEq}) or one of the weakening facts
\isn{gms\_swkT}, \ldots, \isn{gms\_swkEE}, corollaries of the
admissibility of renaming along an insertion (\isn{gms\_swk\_ren}, in
the generated theory GMS\_Wk). The lemmas \isn{gms\_smith\_L\_pi},
\ldots, \isn{gms\_smith\_L\_all} show the same for the former locales,
each assumption a rule \isn{gms\_sd\_*} of the transcription, with one
exception: the identity locale \isn{gms\_xid} assumes uniqueness of
identity proofs (\isn{s\_uip}), which is not a rule of $\TTs$. It is
derived there.

\begin{thm}[Identity proofs equal reflexivity in the explicit transcription; classical]
\label{lem:app-types:uip}
In the explicit transcription at either flag $u$: if $\Delta \vdash w :
\IdT{X}{x}{y}$, $\Delta \vdash X$, $\Delta \vdash x : X$ and $\Delta
\vdash y : X$, then $\Delta \vdash w = \refl : \IdT{X}{x}{y}$.
\isastmt{gms-sd-uip}
\thmnames{\isn{gms\_sd\_uip}}{}
\end{thm}

\paragraph{Proof.}  All steps are derivations in $\TTs$; let $I =
\IdT{X}{x}{y}$.
\begin{enumerate}
\item $\Delta \vdash I$ by identity formation, and $\mathrm{Ok}(\Delta)$
  by \isn{gms\_sder\_ok}.
\item Reflection (\isn{gms\_sd\_idRefl}) at $w$: $\Delta \vdash x = y :
  X$. So $\Delta \vdash \refl : I$ by reflexivity introduction
  (\isn{gms\_sd\_reflI}), and $\Delta \vdash \refl = \refl : I$.
\item The motive. Over the context $I.\Delta$, valid by context
  extension: $\uparrow\!I$ is a type (weakening, \isn{gms\_swkT}); $v_0 :
  \uparrow\!I$ by the assumption rule; weakening step~2 gives $\uparrow\!x =
  \uparrow\!y : \uparrow\!X$, hence $\refl : \uparrow\!I$. Identity
  formation gives the type $C = \IdT{\uparrow\!I}{v_0}{\refl}$ over
  $I.\Delta$.
\item Its instances: $C[\refl] = \IdT{I}{\refl}{\refl}$ and $C[w] =
  \IdT{I}{w}{\refl}$ are types over $\Delta$ (identity formation at $I$
  with the elements of step~2 and the premise $w$, the instance computed
  by the substitution laws), and $\Delta \vdash \refl : C[\refl]$ by
  reflexivity introduction at the equation of step~2.
\item Smith's eliminator (\isn{gms\_sd\_jE}) at $w : I$, the element
  $\refl : C[\refl]$, the motive $C$ over $I.\Delta$ and the type
  $C[w]$: $\Delta \vdash J(w, \refl) : \IdT{I}{w}{\refl}$.
\item Reflection at step~5: $\Delta \vdash w = \refl : I$.
\end{enumerate}

\paragraph{The headline.}  \Cref{thm:tc-smith}:
\isastmt{gms-gml-smith}
\noindent
Here \isn{gms\_gml\_vctx}~$\Gamma$ says that each entry $\Gamma!i$ is a
type derivable in $\Mc$ over $\mathrm{drop}_{i+1}\Gamma$, and
\isn{gms\_gml\_erJ}~$D$~$J$ says that the erased context is Ok in $D$
and the erased judgment is derivable in $D$; for a morphism judgment
$\Jmor{\Delta}{\sigma}{\Gamma}$ it says instead that each $\er{\sigma(i)}$
is an element of $\er{\Gamma!i}$ substituted by the erasures of the
later components.

\paragraph{Proof.}
\begin{enumerate}
\item Interpret the bundle of the former locales at the explicit
  transcription without universe rules (\isn{gmsLA}, by
  \isn{gms\_smith\_L\_all}), and the rule locale \isn{gml\_rules} at its
  five readings (\isn{gmsLR}, each rule assumption discharged by the
  lemma \isn{gms\_i\_*} of the same name).
\item \Cref{lem:app-types:sound} at \isn{gmsLR} gives the reading of
  $J$.
\item Validity of the source context gives validity of the readings,
  $\mathit{iTy}(\mathrm{drop}_{i+1}\Gamma, \Gamma!i)$ for every $i$
  (\isn{gms\_gml\_iCtx}): each entry's derivation is read by step~2.
\item The identity pair is equal at $\Gamma$ over the erased context:
  $\mathrm{MEq}(\er{\Gamma}, v, v, \Gamma)$ (\isn{gms\_MEq\_id}), by
  induction on $\Gamma$ with \isn{gms\_MEq\_up} at each entry, using
  step~3. In particular $\mathrm{Ok}(\er{\Gamma})$
  (\isn{gms\_read\_Ok}).
\item Instantiating the reading of step~2 at the identity pair gives the
  erased judgment (\isn{gms\_read\_Ty}, \ldots, \isn{gms\_read\_ElEq});
  for a morphism judgment, \isn{gms\_read\_Mor} and \isn{gms\_MS\_nth}
  give the element judgments of its components.
\end{enumerate}
\isn{gms\_gmu\_smith} is the same with the universe readings
(\isn{gmsUA}, \isn{gmsUR}, \isn{gml\_urules.gml\_usound}) into $\TTs$.
The forms for the literal transcription follow by \isn{gms\_sderF\_lax}.

\paragraph{Scope.}  The comparison is one-directional: every judgment
of $\Mc$ (resp.\ $\Mu$) over a valid context erases to a derivable
judgment of the explicit transcription. Nothing in this proof goes from
the transcription into the calculi of this paper. The validity of the
source context is a hypothesis of the theorem, used in steps~3 and~4.
The morphism judgment has no counterpart in Smith's rules. The
derivation of uniqueness of identity proofs is the one place where the
target uses a derived rule beyond weakening.

\subsection{Smith's two-valued interpretation}
\label{sec:app-types:phi}

This part is transcribed in full.  It follows the theories \isn{GML\_Phi}
(session \isn{GML\_Sets}) and \isn{GMS\_Phi} (session \isn{GML\_Smith}), after
Smith~\cite{smith88independence}.

\paragraph{The interpretation.}  The truth value $\varphi(A)$ of a type is
defined by recursion on $A$ (\isn{gml\_phi}):
\[
  \varphi(\PiT{A}{B}) = \varphi(A) \to \varphi(B),\quad
  \varphi(\SigT{A}{B}) = \varphi(A) \land \varphi(B),\quad
  \varphi(A + B) = \varphi(A) \lor \varphi(B),
\]
\[
  \varphi(\IdT{A}{a}{b}) = \mathrm{True},\quad
  \varphi(\Fin{k}) = (0 < k),\quad
  \varphi(\NT) = \mathrm{True}.
\]
A context is true when every entry is (\isn{gml\_phiC}).  $\varphi$ reads no
object, and types contain no type variables, so $\varphi(A[\sigma]) =
\varphi(A)$ for every substitution and renaming (\isn{gml\_phi\_subT},
\isn{gml\_phi\_renT}, by structural induction on the type; no induction on
derivations), and in particular $\varphi(B[a]) = \varphi(B)$ and
$\varphi(C^{\Sx}) = \varphi(C)$ for the motive substitutions
(\isn{gml\_phi\_inst}).

\paragraph{The instance.}  The interpretation \isn{gml\_phiI} instantiates the
rule locale \isn{gml\_rules} (\cref{lem:app-types:sound}) at five predicates:
\begin{align*}
  \mathit{Ty}(\Gamma, A) &\iff \mathrm{True}, &
  \mathit{TyEq}(\Gamma, A, B) &\iff \varphi(A) = \varphi(B),\\
  \mathit{El}(\Gamma, a, A) &\iff (\varphi(\Gamma) \to \varphi(A)), &
  \mathit{ElEq}(\Gamma, a, b, A) &\iff \mathrm{True},\\
  \mathit{Mor}(\Delta, \sigma, \Gamma) &\iff (\varphi(\Delta) \to \varphi(\Gamma)).
\end{align*}
Every rule assumption but one is closed by simplification with the invariance
laws and propositional reasoning.  For example, $\Pi$-introduction turns
$\varphi(A, \Gamma) \to \varphi(B)$ into $\varphi(\Gamma) \to (\varphi(A) \to
\varphi(B))$; $\Pi$-elimination gives $\varphi(B[a])$, which equals
$\varphi(B)$, from $\varphi(A) \to \varphi(B)$ and $\varphi(A)$; the
recursor's conclusion $\varphi(C[n])$ follows from its zero premise,
since $\varphi(C[n]) = \varphi(C) = \varphi(C[0])$.  The one hand case
is the eliminator of the finite type $\Fin{k}$: from the branches
$\varphi(\Gamma) \to \varphi(C[m_k])$ for every $m < k$ and the scrutinee's
$\varphi(\Gamma) \to 0 < k$, assume $\varphi(\Gamma)$; then $0 < k$, so the
branch at $m = 0$ exists, and it gives $\varphi(C[c])$, since every
substitution instance of $C$ has the value $\varphi(C)$.

\begin{lem}[Soundness of the two-valued interpretation; classical]
\label{lem:app-types:phi}
At both flags: if $\Jel{\Gamma}{a}{A}$ is derivable and $\Gamma$ is true, then
$\varphi(A)$; if $\Jteq{\Gamma}{A}{B}$ is derivable, then $\varphi(A) =
\varphi(B)$; a derivable morphism sends a true context to a true one.  Hence
over a true context no type $A$ with $\varphi(A)$ false has a derivable
element.
\thmnames{\isn{gml\_phi\_sound}, \isn{gml\_phi\_not\_der}}{}
\end{lem}

\noindent
\emph{Proof.}  \Cref{lem:app-types:sound} at the instance \isn{gml\_phiI}, read
through \isn{gml\_holds}.\qed

\paragraph{The headlines.}  The empty context is true.  $\varphi(\Fin{0})$ is
false, which gives \isn{gml\_phi\_consistent}.  $\varphi(\IdT{A}{a}{b} \to
\Fin{0}) = (\mathrm{True} \to \mathrm{False})$ is false for every $A$, $a$,
$b$, which gives \isn{gml\_phi\_no\_neg\_id}.  For Peano's fourth axiom,
$\varphi(\PiT{n:\NT}{(\IdT{\NT}{0}{\Sx\,n} \to \Fin{0})}) = \mathrm{True} \to
(\mathrm{True} \to \mathrm{False})$ is false, which gives
\isn{gml\_phi\_peano4} at the flag with $\NT$.  These are \cref{thm:tc-phi}.

\paragraph{The transcription.}  $\varphi$ extends to the syntax of the
transcription with two more clauses, the universe and the decoding both read
as true (\isn{gms\_phi}); the judgments are read as above, context validity
and type judgments as true (\isn{gms\_phiJ}).  No rule locale covers the
transcription, so the literal calculus gets one direct rule induction over
\isn{gms\_derF} at the flag without universe (\isn{gms\_phi\_sound}: every
judgment it derives there holds in the interpretation).  Two cases are worked
by hand: the assumption rule, where the looked-up entry is one of the
context's entries and so true when the context is; and the finite-type
eliminator, as above.  The other cases close by simplification.  Then:
\begin{itemize}
\item the literal calculus $\TTln$: \isn{gms\_phi\_not\_der\_lax}, and its
  instances \isn{gms\_phi\_consistent\_lax}, \isn{gms\_phi\_no\_neg\_id\_lax},
  \isn{gms\_phi\_peano4\_lax};
\item the explicit calculus $\TTsn$, through the inclusion of its derivations
  in the literal one (\isn{gms\_sderF\_lax}): \isn{gms\_phi\_not\_der\_strict}
  and the three \isn{\_strict} instances;
\item the Church-style $\TTan$, through the erasure of its derivations into
  the explicit calculus at the same flag (\isn{gmsa\_er\_sder}), reading the
  erased types: \isn{gmsa\_phi\_not\_der} and \isn{gmsa\_phi\_consistent},
  \isn{gmsa\_phi\_no\_neg\_id}, \isn{gmsa\_phi\_peano4}.
\end{itemize}
These are \cref{thm:tc-phi-smith}.  The comparison corollary
\isn{gms\_gml\_N0\_lax} (if $\TTln$ derives no closed element of $\Fin{0}$,
neither does $\Mc$; from \cref{thm:tc-smith} and \isn{gms\_sderF\_lax}),
applied to \isn{gms\_phi\_consistent\_lax}, gives \isn{gms\_phi\_gml\_N0}: the
statement of \isn{gml\_phi\_consistent} at $\Mc$ by a second route.

\paragraph{Scope.}  Element equations are read as true, so the interpretation
validates every extension of the calculus that makes all elements of a type
equal, and it cannot show that $0 = \Sx\,0 : \NT$ is not derivable.  It does
not extend to the universe (argued, after
Smith~\cite[section~3.4]{smith88independence}).  The HOL proof is not
claimed to be finitary.

\subsection{The term model (structured sketch)}
\label{sec:app-types:tm}

This part follows the session \isn{GML\_TM} (a child of \isn{GML\_Smith};
theories \isn{GTM\_Step}, \isn{GTM\_Rel}, \isn{GTM\_Tgt}, \isn{GTM\_Form},
\isn{GTM\_Strict}, \isn{GTM\_Inst}, \isn{GTM\_Sim}, and the test theory
\isn{GTM\_Check}).  It is a structured sketch: the 43 former obligations and
the 87 cases of the direct induction are summarized by name, and the steps
that carry the idea are written out.  The model is built on the syntax
without annotations, the target of the erasure (\isn{gms\_ob},
\isn{gms\_ty}); $\rho$ ranges over \emph{environments}, maps from variables
to such terms (open terms allowed), $t[\rho]$ is simultaneous substitution
(\isn{gms\_subO}), and $x.\rho$ is $\rho$ extended by $x$ as variable~$0$
(\isn{case\_nat}).

\paragraph{1. The step and evaluation} (\isn{GTM\_Step}).  The weak-head step
\isn{gtm\_st} has eight computation rules and six congruences on the
principal argument:
\isastmt{gtm-st}
\begin{enumerate}
\item \emph{Determinism} (\isn{gtm\_st\_det}): rule induction on the first
  step, with case analysis of the second.  The values ($\lambda$, pairs,
  injections, $\refl$, $m_k$, $0$, successors, variables) do not step
  (\isn{gtm\_nst\_Lam} and its companions), so a computation rule and a
  congruence never apply to the same term.
\item Hence two reductions from one term are comparable (\isn{gtm\_red\_det}),
  and two normal forms reached from one term are equal (\isn{gtm\_red\_nf2}).
\item \emph{Evaluation} (\isn{gtm\_nv}):
\isastmt{gtm-nv}
  It is unique (\isn{gtm\_nv\_unique}, by induction on the evaluation: a term
  reduces to at most one value of each shape, and never to both $0$ and a
  successor, \isn{gtm\_red\_val}, from step~2) and closed under head
  expansion (\isn{gtm\_nv\_exp}).
\end{enumerate}

\paragraph{2. The relations} (\isn{GTM\_Rel}).  $x \sim_{A,\rho} y$
(\isn{gtm\_EL}~$A$~$\rho$~$x$~$y$) and the type equality $(A, \rho) \approx
(B, \rho')$ (\isn{gtm\_TyR}) are defined by recursion on $A$, with the clauses
of \cref{sec:tcalc:tm}.  At $\Pi$: $f \sim f'$ when $x \sim_{A,\rho} x'$
implies $f\,x \sim_{B, x.\rho} f'\,x'$, and $(\PiT{A}{B}, \rho) \approx
(\PiT{A'}{B'}, \rho')$ when $(A, \rho) \approx (A', \rho')$ and $x
\sim_{A,\rho} x'$ implies $(B, x.\rho) \approx (B', x'.\rho')$.  The element
relation of a type is always read on the left side.  Substitution moves into
the environment: $\sim_{A[\sigma], \rho}$ is $\sim_{A, \sigma[\rho]}$
(\isn{gtm\_EL\_sub}), and likewise for the type equality on each side
(\isn{gtm\_TyR\_subL}, \isn{gtm\_TyR\_subR}); each by induction on $A$.

\paragraph{3. The closure theorem} (\isn{gtm\_per}).  For every type $A$ the
property $\mathrm{PER}(A)$ (\isn{gtm\_PER}) holds: whenever $(A, \rho) \approx
(A', \rho')$, (a)~$(A', \rho') \approx (A, \rho)$; (b)~$(A', \rho') \approx
(A'', \rho'')$ implies $(A, \rho) \approx (A'', \rho'')$; (c)~$\sim_{A,\rho}$
and $\sim_{A',\rho'}$ are the same relation; (d,e)~$\sim_{A,\rho}$ is
symmetric and transitive; (f)~$x \sim_{A,\rho} y$ and $d$ reducing to $x$
give $d \sim_{A,\rho} y$.
\begin{enumerate}
\item The proof is a structural induction on $A$.  At each former the
  introduction lemma \isn{gtm\_PER\_I} asks the six parts in the order
  (a), (b), (c), (d), (e), (f); part~(c) may use the reflexivity
  $(A, \rho) \approx (A, \rho)$, which (a) and (b) give, so there is no
  circularity.
\item The $\Pi$ case (\isn{gtm\_PER\_Pi}) uses only the hypotheses for $A$
  and $B$.  For (a): given $x' \sim_{A',\rho'} x$, part~(c) at $A$ turns it
  into a relation at $(A, \rho)$, part~(d) at $A$ reverses it, and part~(a)
  at $B$ gives the type equality in the other direction.  Part~(f) holds
  because a head expansion of $f$ is a head expansion of $f\,x$ (the
  congruence on the function position) and part~(f) at $B$ applies.
\item The cases $\Sigma$, $+$ and $\Fin{k}$ (\isn{gtm\_PER\_Sig},
  \isn{gtm\_PER\_Plus}, \isn{gtm\_PER\_Fin}) use, for transitivity, that a
  term reduces to at most one value of each shape (\isn{gtm\_red\_val}),
  and, for head expansion, that reductions compose (\isn{gtm\_red\_trans}).
  At $\NT$ (\isn{gtm\_PER\_Nat}) the same two roles are played by the
  uniqueness and the head expansion of evaluation (\isn{gtm\_nv\_unique},
  \isn{gtm\_nv\_exp}).  The identity case (\isn{gtm\_PER\_Id}) is
  immediate, since its relation looks at the proofs only for their
  reducing to $\refl$; the universe and decoding cases are trivial, since
  their relations are empty and they are equal to no type.
\end{enumerate}

\paragraph{4. Contexts and judgments} (\isn{GTM\_Tgt}).  The context relation
\isn{gtm\_CR}~$\Delta$~$\rho$~$\rho'$ relates two environments entrywise, at
each entry type under the tails, and is a partial equivalence at every
context (\isn{gtm\_CR\_sym}, \isn{gtm\_CR\_trans}).  A type $X$ is
\emph{semantic over} $\Delta$ (\isn{gtm\_TyOK}) when related environments give
$(X, \rho) \approx (X, \rho')$, and $\Delta$ is \emph{valid} (\isn{gtm\_KC})
when each entry is semantic over the part below it.  The five judgments
(\isn{gtm\_jC}, \isn{gtm\_jT}, \isn{gtm\_jTE}, \isn{gtm\_jE},
\isn{gtm\_jEE}) assert validity and, at every related pair, the type equality
of the type with itself (or with the second type) and the relation of the two
closings.  At the empty context the identity environment is a related pair,
so a closed element equation gives $a \sim_{A,\mathrm{id}} b$ for the terms
themselves (\isn{gtm\_jEE\_closed}).

\begin{lem}[The transfer lemma; classical]
\label{lem:app-types:transfer}
If $Z$ is semantic over $X.\Delta$, $\rho$ is related to itself at $\Delta$,
$(X, \rho) \approx (X, \rho)$ and $u \sim_{X,\rho} v$, then $\sim_{Z, u.\rho}$
and $\sim_{Z, v.\rho}$ are the same relation.
\thmnames{\isn{gtm\_transfer}}{}
\end{lem}

\noindent
\emph{Proof.}  The extended environments $u.\rho$ and $v.\rho$ are related at
$X.\Delta$, so $(Z, u.\rho) \approx (Z, v.\rho)$, and part~(c) of the closure
theorem applies.\qed

\paragraph{5. The interface obligations} (\isn{GTM\_Tgt}, \isn{GTM\_Form}).
The judgments meet the 22 assumptions of the abstract target \isn{gms\_tgt}
of Appendix~\ref{sec:app-types:smith}: five of substitution algebra, closed
by the syntax's own laws, and 17 rules (the context rules, the variable rule,
weakening at the four judgment forms, the equality and conversion rules, and
substitution of an element, and of equal elements, into a type), each a lemma
\isn{gtm\_s\_*} (\isn{gtm\_tgt}).  They meet the 43 rule assumptions of the six
former locales: $\Pi$~8, $\Sigma$~7, $+$~10, identity~5, finite types~5,
$\NT$~8.  The introduction rules hold by the clauses of the relation; the
computation rules by head expansion (part~(f)); every elimination with a motive
(split, case, the finite eliminator, the recursor) by the transfer lemma, which
moves the motive's relation from the eliminated term to the value it reduces
to; application and the identity eliminations by the clauses of the
relation.  The recursor is the one case that uses validity.

\begin{lem}[The recursor; classical]
\label{lem:app-types:tmrec}
Let $\rho$ and $\rho'$ be related at $\Delta$, let the motive $Z$ be semantic
over $\NT.\Delta$, let the zero branches $y, y'$ be related at $Z[0]$ under
$\Delta$, and let the step branches $s, s'$ be related at $Z[\Sx\,v_1]$ under
$Z.\NT.\Delta$.  If $u$ and $u'$ both evaluate to $k$, then $\recN(u, y[\rho],
s[\rho^{\Uparrow\Uparrow}]) \sim_{Z, u.\rho} \recN(u', y'[\rho'],
s'[\rho'^{\Uparrow\Uparrow}])$.
\thmnames{\isn{gtm\_rec\_ind}}{}
\end{lem}

\noindent
\emph{Proof.}  Induction on $k$.
\begin{enumerate}
\item $k = 0$: $u$ and $u'$ reduce to $0$, so the two recursors reduce, by
  the congruence on the principal argument and the zero rule, to $y[\rho]$
  and $y'[\rho']$, which are related at $(Z, 0.\rho)$.  Head expansion gives
  the relation for the recursors at $(Z, 0.\rho)$, and the transfer lemma at
  $u \sim_{\NT} 0$ moves it to $(Z, u.\rho)$.
\item $k + 1$: $u$ reduces to $\Sx\,v$ and $u'$ to $\Sx\,v'$, with $v, v'$
  evaluating to $k$.  The recursors reduce to the step branches at $v$ and
  at the recursor applied to $v$.  The induction hypothesis relates the two
  recursors at $v, v'$ at $(Z, v.\rho)$; together with $v \sim_{\NT} v'$ the
  extended environments are related at $Z.\NT.\Delta$, so the step premise
  relates the two step instances at $(Z[\Sx\,v_1], \ldots) = (Z, (\Sx\,v).\rho)$.
  Head expansion, then the transfer lemma from $\Sx\,v$ to $u$.\qed
\end{enumerate}
The hypothesis that $Z$ is semantic over $\NT.\Delta$ is used at the
intermediate values and at the final transfer.  The target's recursor rule
has no premise saying that the motive is a type over $\NT$; the hypothesis is
read off the validity of the step premise's context $Z.\NT.\Delta$
(\isn{gtm\_jEE\_KC\_TyOK}).  Validity is used nowhere else beyond the
context's own.

\paragraph{6. Assembly} (\isn{GTM\_Inst}).  The source signature and the six
former locales hold at the term-model judgments (\isn{gtm\_L\_psig},
\isn{gtm\_L\_pi}, \ldots, \isn{gtm\_L\_all}), each syntactic assumption
(erasure, source substitution, target substitution under binders) by the same
simplification as for the transcription, each semantic one by
paragraph~5.  The interpretation \isn{gtmLA} of the bundle and the
interpretation \isn{gtmLR} of the rule locale \isn{gml\_rules} at its five
readings follow, and \cref{lem:app-types:sound} at \isn{gtmLR} reads every
judgment derivable in $\mathsf M^n$, at either flag, into the model.  At the
empty context this gives, for derivable $\Jel{[]}{a}{A}$ and
$\Jeleq{[]}{a}{b}{A}$, the relations $\er{a} \sim_{\er{A},\mathrm{id}}
\er{a}$ and $\er{a} \sim_{\er{A},\mathrm{id}} \er{b}$ (\isn{gtm\_closed\_El},
\isn{gtm\_closed\_ElEq}).

\paragraph{7. Back to the annotated terms} (\isn{GTM\_Sim}).  The step
\isn{gtm\_gst} on the calculus's terms (\cref{sec:tcalc:tm}) has the same
rules except the two for $J$, which the calculus lacks, with the annotations and motives carried along unchanged.
\begin{enumerate}
\item \emph{Forward} (\isn{gtm\_sim\_fwd}): a step of an annotated term is a
  step of its erasure, by rule induction, with the erasure commuting with the
  two instantiations (\isn{gtm\_er\_inst}, \isn{gtm\_er\_inst2}).
\item \emph{Backward} (\isn{gtm\_sim\_bwd}): if the erasure of $a$ steps to $c$,
  then $a$ steps to some $b$ with erasure $c$; by rule induction on the
  erased step, with head inversion of the erasure at each of the fourteen
  term formers (\isn{gtm\_er\_inv}).  The erased step's $J$ rules cannot fire,
  since no erased annotated term has $J$ at its head.
\item Both extend to reduction, and give $\isn{gtm\_gnv}~a~k$ exactly when
  $\isn{gtm\_nv}~\er{a}~k$ (\isn{gtm\_gnv\_iff}, by induction on either
  evaluation).  Determinism of the annotated step is not used: uniqueness
  transfers through this equivalence (\isn{gtm\_gnv\_unique}).
\item With the step extended by a congruence under the successor
  (\isn{gtm\_gstS}), an evaluating term reduces to its numeral literally
  (\isn{gtm\_gnv\_red}, by induction on the evaluation).
\end{enumerate}

\paragraph{8. The headlines} (\cref{thm:tc-tm-eval,thm:tc-tm-con}).
\begin{enumerate}
\item \isn{gtm\_eval}, \isn{gtm\_eval\_unique}: at $A = \NT$ the closed relation
  of paragraph~6 says that $\er{a}$ evaluates to some $k$; paragraph~7 moves
  this to $a$, with uniqueness.  \isn{gtm\_eval\_red} adds paragraph~7, step~4.
\item \isn{gtm\_eval\_eq}: the closed relation at $\NT$ for an equation gives
  one $k$ for both sides.  \isn{gtm\_num\_inj}: the numeral $\Sx^j\,0$
  evaluates to $j$ (\isn{gtm\_gnv\_num}), so \isn{gtm\_eval\_eq} and uniqueness
  give $j = k$.
\item \isn{gtm\_no\_0eqS}: a derivation would relate $0$ and $\Sx\,0$ at $\NT$,
  that is, give one $k$ with $0$ evaluating to $k$ and $\Sx\,0$ evaluating to
  $k$; but $0$ evaluates only to $0$ and $\Sx\,0$ only to successors
  (\isn{gtm\_nv\_Zero}, \isn{gtm\_nv\_Suc}).
\item \isn{gtm\_no\_id01}: the relation at $\IdT{\NT}{0}{\Sx\,0}$ includes the
  relation of the endpoints at $\NT$, impossible as in step~3.
\item \isn{gtm\_no\_Fin0}: a closed element of $\Fin{k}$ reduces to some $m_k$
  with $m < k$ (\isn{gtm\_eval\_Fin}), and there is no $m < 0$.\qed
\end{enumerate}

\paragraph{9. The transcription} (\isn{GTM\_Strict}).  The model reads the
judgments of the transcription directly (\isn{gtm\_sholds}: validity of a
context is \isn{gtm\_jC}, and the other four forms are the target
judgments), and one rule induction proves (\isn{gms\_sder\_noU} is $\TTsn$,
the explicit transcription without universe rules):
\isastmt{gtm-strict-sound}
\begin{enumerate}
\item The induction has 87 cases.  The 22 universe rules are stated at the
  flag True and do not occur at False.  The other 65 are discharged by named
  lemmas: the target lemmas of paragraphs~4 and~5, and those added for the
  transcription, namely the context rules, the full-context variable rule
  (\isn{gtm\_s\_assum}), substitution into elements (\isn{gtm\_s\_subEl},
  \isn{gtm\_s\_subElEq}), the reflexive equality rules, and Smith's $J$ with
  its equality and computation rules (\isn{gtm\_s\_jE}, \isn{gtm\_s\_jEq},
  \isn{gtm\_s\_jBeta}).
\item The $J$ cases use the conjuncts of the identity relation that say both
  proofs reduce to $\refl$: $J(c, d)$ then reduces to $d$ (\isn{gtm\_red\_J}),
  and head expansion with the transfer lemma at $c \sim \refl$ closes the case.
  The motive premise of the explicit transcription supplies the semanticity
  that the transfer lemma takes as a premise; the literal transcription lacks it, which is
  why it is not covered.
\item The headlines follow as in paragraph~8 from the closed readings
  (\isn{gtm\_strict\_closed\_El}, \isn{gtm\_strict\_closed\_ElEq}), on the
  transcription's own type-free terms, with \isn{gtm\_snum}~$k$ evaluating to
  $k$ (\isn{gtm\_nv\_snum}).  For $\TTan$, the erasure of its derivations into
  the explicit transcription (\isn{gmsa\_er\_sder}) gives
  \isn{gtm\_church\_no\_0eqS} and \isn{gtm\_church\_eval}.  These are
  \cref{thm:tc-tm-smith}.
\end{enumerate}

\paragraph{Scope.}  The reduction relation is the calculus's computation
rules at principal arguments, with the finite eliminator's index unchecked.
Nothing is proved about open terms, normalization, confluence beyond
determinism, decidability, derivability in the calculus of the equation of an
element with its numeral, or a universe.  The test theory \isn{GTM\_Check}
checks at build time that the headlines of paragraph~8 contain the rule
induction, \isn{gtm\_tgt}, \isn{gtm\_per}, \isn{gtm\_rec\_ind} and
\isn{gtm\_L\_all}, that the evaluation headlines contain \isn{gtm\_sim\_bwd},
that the transcription's headlines contain \isn{gtm\_strict\_sound} and not
the rule induction, and that no headline contains a soundness or consistency
fact of a host, of the reading at sets or of the two-valued interpretation;
live controls confirm that these tests fire.

\section{The Reading at Codes and the Frontier: Proofs}
\label{sec:app-codes}

This appendix gives the proofs behind \cref{sec:tcodes,sec:pgfront}.  It
has three parts.  The first, Appendices~\ref{sec:app-codes:defs}
to~\ref{sec:app-codes:guards}, is the reading of the type calculus at
codes: its definitions, the generic soundness theorem at an abstract
former of the product clause, and its two instances, \rga at the
positivity guard and the hosts with arithmetic totality.  The second,
Appendix~\ref{sec:app-codes:val}, derives the numeral values of
compiled codes and the consistency results.  The third,
Appendix~\ref{sec:app-codes:front}, gives the proofs of the frontier:
Curry's argument, the control at a non-positive domain, the soundness
of the two adoption systems for their certificate semantics, and the
undecided membership between two elements of the core.

The three parts are treated differently.  The generic soundness theorem
is a \emph{structured sketch}: the mechanized proof is one rule
induction over a generated calculus of 65 rules, each case closed by a
family of lemmas of the reading, and a full transcription would be many
times longer than this appendix.  The sketch states the induction and its motive,
lists the case-lemma families with the theory that proves each, and
works in full the product clause with its introduction and elimination,
the genericity of products, abstraction and application, saturation,
the recursor, and the step at which arithmetic totality enters; it
claims no more than that.  The second and third parts are transcribed
in full, except where they rest on machinery that a companion paper's
appendix transcribes, which is then cited by its title there.

The theories are those of the sessions \isn{GML\_Codes} (the generic
layer: \isn{GMK\_Kit}, \isn{GMK\_Imp}, \isn{GMK\_Per}, \isn{GMK\_K}, the
per-former theories \isn{GMK\_FNat}, \isn{GMK\_FPi}, \isn{GMK\_FSg},
\isn{GMK\_FPl}, \isn{GMK\_FId}, \isn{GMK\_FFin}, then \isn{GMK\_Syntax},
\isn{GMK\_XPi}, \isn{GMK\_Guard}, \isn{GMK\_Inst} and the headlines
\isn{GMK\_Main}), \isn{GML\_Codes\_ATI} (\isn{GMA\_Host},
\isn{GMA\_Omega}, \isn{GMA\_Main}), \isn{GML\_PG} (\isn{GPG\_Val},
\isn{GPG\_Curry}, \isn{GPG\_Controls}) and \isn{PG\_Frontier}
(\isn{PGF\_Adopt}, \isn{PGF\_AdoptI}, \isn{PGF\_HC}).  \isn{GMK\_Syntax}
is generated by the script \isn{GML\_Codes/tools/gen\_guard.py} from the
rule table of the type calculus.  Throughout, $\Theta \vdash \varphi$ is
derivability in the host named by the context of the statement, and a
step that is a derivation inside a system names that system.

\subsection{Definitions of the reading}
\label{sec:app-codes:defs}

\paragraph{The erased syntax and the codes.}  The reading does not see
the calculus $\Mc$ of \cref{sec:tcalc} directly.  It sees the
\emph{erasure} $\er{-}$ of its judgments into the untyped syntax of the
comparison with Smith's rules (\isn{gms\_erT}, \isn{gms\_erO}; the
syntax of \cref{sec:tcalc:smith}).  Erasure drops the domain annotation
of each $\lambda$ and the motive of each eliminator, and keeps everything
else.  The erased types are
$\PiT{A}{B}$, $\SigT{A}{B}$, $A + B$, $\IdT{A}{a}{b}$, $\Fin{n}$, $\NT$,
and two universe forms $\UT$ and $\TdT{a}$ that the image of $\Mc$ never
contains.  A \emph{closing} of a type is a pair $(\tau, \rho)$: $\tau$
is a substitution of erased objects for the type's free object
variables, and $\rho$ is an \emph{environment}, a list of host
expressions for the codes of the free variables of those objects.  Three
operations on codes are used throughout; each is a fixed formula of
\rga.
\begin{itemize}
\item \emph{Compilation} $\Cc{t}{\rho}$ (\isn{gmkC}) is the closure
  conversion of \cref{sec:tcodes:machine}: the code of the erased object
  $t$ at the environment $\rho$.  $\rho[i]$ (\isn{cmLk}) is the $i$-th
  entry of $\rho$, and the numeral code of $0$ beyond its end.
\item The \emph{value relation} $\Val(c, v)$ (\isn{cmVal}) says that the
  machine started at the state $\langle c, []\rangle$ reaches the state
  $\langle \text{numeral code of } v, []\rangle$ after some number of
  steps.
\item \emph{Joinability} $\mathsf{Jn}(c, d)$ (\isn{dfJn}) says that for
  some step counts $J, J'$ and at every stack $\sigma$, the run of
  $\langle c, \sigma\rangle$ for $J$ steps and the run of $\langle d,
  \sigma\rangle$ for $J'$ steps reach the same state.
\end{itemize}
The machine laws below are \rga derivations at variables, carried into
every host by the substitution transfer of
Appendix~\ref{sec:app-codes:kit}: joinability transports values
(\isn{rim\_df\_jn\_val}), commutes with the two projections of a pair
code and with application (\isn{rim\_df\_jn\_P0}, \isn{rim\_df\_jn\_P1},
\isn{rim\_df\_jn\_app}), is reflexive and transitive
(\isn{rim\_df\_jn\_refl}, \isn{rim\_df\_jn\_trans}); a closure applied to
an argument is joinable with its body compiled at the extended
environment, $\mathsf{Jn}(\cmapp{\Cc{\lambda y}{\rho}}{a}, \Cc{y}{a ::
\rho})$ (\isn{rim\_gmk\_beta}); and, writing $\hat m$ for the numeral code
of an expression $m$ (\isn{cmNum}) and $\mathsf{Rc}(x, y, s)$ for the
machine's recursor applied to the codes $x$, $y$, $s$ (\isn{gmkRc}),
\[
  \mathsf{Jn}(\mathsf{Rc}(\hat{\mathbf 0}, y, s), y), \quad
  \mathsf{Jn}\bigl(\mathsf{Rc}(\widehat{\Sx n}, y, s),
    \cmapp{\cmapp{s}{\hat n}}{\mathsf{Rc}(\hat n, y, s)}\bigr), \quad
  \mathsf{Jn}(\mathsf{Rc}(x, y, s), \mathsf{Rc}(\hat v, y, s))
  \text{ when } \Val(x, v)
\]
(\isn{rim\_cm\_jn\_rec0}, \isn{rim\_cm\_jn\_recS},
\isn{rim\_cm\_jn\_recv}): the zero row, the successor row and the
value row, which replaces the recursor's first code by the numeral
code of its value.  The relation of the natural numbers is
\[
  \per{\NT}(z, z') \;\ldef\; \exists v.\,\Val(z, v) \land \Val(z', v)
\]
(\isn{dper}~\isn{DN}), the data fragment's relation at $\NT$.  It is
saturated along joinability (\isn{rim\_df\_sat}): from $\mathsf{Jn}(y,
z)$, $\mathsf{Jn}(y', z')$ and $\per{\NT}(z, z')$ follows
$\per{\NT}(y, y')$.

\paragraph{The former and its canonical datum.}  The product clause of
the relation has one place where a conditional occurs, and the generic
development leaves it abstract.  A \emph{former} (type \isn{rim\_fmr})
is a function $\mathsf{imp}(D, x, x', w, \vec e, b)$ from an erased type
$D$, three host expressions, a list $\vec e$ of host expressions and a
body $b$ to a host expression.  It is applied at a \emph{canonical
datum}: for a type $X$ under a closing, $U(X)$ (\isn{rim\_U}) is the
sorted list of the free object variables of $X$, and $D_c(X)$
(\isn{rim\_Dc}) is $X$ with these variables renumbered densely, $U(X)_i
\mapsto i$.  The former receives $D_c(X)$ as its datum and the
environment entries $\rho[U(X)_0], \rho[U(X)_1], \ldots$ as its
\emph{slots}.  The datum is invariant under every strictly monotone
renaming of the closing (\isn{rim\_Dc\_ren}).  Every syntactic law of the
relation therefore holds as an equation for every former: type
substitution (\isn{rim\_per\_sub}), renaming (\isn{rim\_per\_ren}) and
agreement of closings on free variables (\isn{rim\_per\_agree}) with no
assumption on the former; host substitution, lifting and single and
$\beta$-substitution (\isn{rim\_per\_subf}, \isn{rim\_per\_lift},
\isn{rim\_per\_sub1}, \isn{rim\_per\_bsub}) under the former's
substitution law \isn{rim\_impS}; and well-formedness under the former's
well-formedness law.  \isn{rim\_impS} says that a host substitution $g$
commutes with the former: $g(\mathsf{imp}(D, x, x', w, \vec e, b)) =
\mathsf{imp}(D, gx, gx', gw, g\vec e, gb)$.  The type size
\isn{rim\_tsz} (the number of type constructors) is invariant under
substitution, renaming and canonicalization; it grades the
well-formedness law for tables of extension constants
(\isn{rim\_per\_Wlv}, \isn{rim\_hyp\_Wlv}), the form that the appendix on the
strict rule-implication uses (Appendix~\ref{sec:app-rimp}).

\paragraph{The relation.}  A type is \emph{positive} (\isn{gmk\_pos})
when it is built from $\NT$ and the finite types by identity, $\Sigma$
and $+$, never by $\Pi$ (the source version is \isn{gml\_pos},
\cref{thm:tk-pos}; \isn{gmk\_pos\_er} says the two agree through
erasure).  At a positive type $A$ the \emph{witnessed matrix}
$\mathsf{mat}_A(\tau, \rho; x, x', w)$ (\isn{gmk\_mat}) is a quantifier-free
formula.  At $\NT$ it says that the run of $x$ for the first component
of $\mathrm{snd}(w)$ steps and the run of $x'$ for the second reach the
state of the value $\mathrm{fst}(w)$ (\isn{gmk\_matN}); at $\Fin{m}$ it
adds that this value is below $m$; at $\Sigma$, $+$ and identity it
combines the matrices of the components, the witness a pair of
component witnesses.  The \emph{hypothesis} at a domain $A$ is
\[
  \mathsf{hyp}_A(\tau, \rho; x, x', w) \;\ldef\;
  \begin{cases}
    \mathsf{mat}_A(\tau, \rho; x, x', w) & \text{if } A \text{ is positive,}\\
    \per{A}(\tau, \rho; x, x') & \text{otherwise}
  \end{cases}
\]
(\isn{rim\_hyp}).  The relation $\per{X}(\tau, \rho; z, z')$ at a former
(\isn{rim\_per}) is defined by recursion on $X$.  Its clauses at $\NT$,
$\Fin{m}$, identity, $\Sigma$ and $+$ are those of
\cref{sec:tcodes:per}, the same for every former; for instance
\[
  \per{\SigT{A}{B}}(\tau, \rho; z, z') \;\ldef\;
  \per{A}(\tau, \rho; P_0z, P_0z') \land
  \per{B}(\tau^{+}, P_0z :: \rho; P_1z, P_1z'),
\]
with $P_0, P_1$ the projection codes and $\tau^{+}$ the closing shifted
under one binder (\isn{gms\_upS}).  At $\UT$ and $\TdT{a}$ the relation
is $0 = \Sx\,0$.  The product clause is
\[
  \per{\PiT{A}{B}}(\tau, \rho; z, z') \;\ldef\;
  \forall x\,\forall x'\,\forall w.\;
  \mathsf{imp}\bigl(D_c(\tau A),\, x, x', w,\, \vec\rho_{3,A},\,
     \per{B}(\tau^{+}, x :: \rho_3; \cmapp{z_3}{x}, \cmapp{z'_3}{x'})\bigr).
\]
The binders are de~Bruijn indices $2, 1, 0$; under them $\rho_3$, $z_3$
and $z'_3$ are $\rho$, $z$ and $z'$ lifted by three.  For an environment
$\rho$, $\vec\rho_A$ lists the slots $\rho[U(\tau A)_i]$, so the slots of
the clause, $\vec\rho_{3,A}$, are taken from the lifted environment
$\rho_3$.  The clause mentions no implication connective.  The
following identity is what makes the former meaningful.

\begin{lem}[Decoding; classical]
\label{lem:app-codes:decode}
For every former, $\mathsf{hyp}_{D_c(\tau A)}(\mathrm{id}, \vec\rho_A; x,
x', w) = \mathsf{hyp}_A(\tau, \rho; x, x', w)$: the hypothesis at the
canonical datum, under the identity closing and the slots as
environment, is the hypothesis at the original closing.
\thmnames{\isn{rim\_decode}}{}
\end{lem}

\noindent
\emph{Proof.}  Let $U = U(\tau A)$ and $M = |\rho| + 1 + \sum U$.  Define
$s(i) = U_i$ for $i < |U|$ and $s(i) = M + i$ otherwise.  $s$ is strictly
monotone because $U$ is sorted and every entry of $U$ is below $M$, and
$\rho[s(i)] = \vec\rho_A[i]$ for every $i$.  The datum is $\tau A$
renamed by the index map of $U$, so by \isn{rim\_hyp\_sub} the left side
is the hypothesis at $\tau A$ under the closing that sends each variable
$U_k$ to the variable $k$, at the environment $\vec\rho_A$; renaming by $s$
(\isn{rim\_hyp\_ren}) turns it into the hypothesis at $\tau A$ under a
closing that agrees with the identity on the free variables of $\tau A$
and environment $\rho$; agreement (\isn{rim\_hyp\_agree}) replaces that
closing by the identity; and \isn{rim\_hyp\_sub} once more gives the
hypothesis at $A$ under $\tau$.  \qed

\paragraph{\rga's implication as a former.}  The relation \isn{gmk\_per}
of \cref{sec:tcodes:per} is the instance at
\[
  \mathsf{imp}_{\mathrm R}(D, x, x', w, \vec e, b) \;\ldef\;
  \mathsf{hyp}^{\mathrm R}_D(\mathrm{id}, \vec e; x, x', w) \to b
\]
(\isn{rim\_impR}), \rga's implication at the hypothesis \isn{gmk\_hyp}
of that relation.  \isn{rim\_per\_R} proves $\mathsf{per}$ at
$\mathsf{imp}_{\mathrm R}$ equal to \isn{gmk\_per} by induction on the
type; the product case is \cref{lem:app-codes:decode}.  The facts
\isn{gmk\_X} of the theories \isn{GMK\_Per} to \isn{GMK\_Inst} are
\emph{re-exports} of the generic facts \isn{rim\_X}: each is the
generic fact instantiated at this former and rewritten by these
folding equations (attribute \isn{rim\_ceq}) into a statement about
\isn{gmk\_per}, under the name \isn{gmk\_X}.  A second instance, a constant-headed spine
(\isn{rim\_impX}), is the former of the strict rule-implication.

\paragraph{The host interface.}  The generic development runs in two
locales over a \emph{signature extension of \rga's syntax}: the
expressions are \rga's, the well-formedness predicate $W$ extends
\isn{wft} and is closed under the constructors and substitution, the
head-step relation $HS$ extends \isn{hstep} (\isn{gsig},
\isn{gcalc\_sig}).  The calculus has \rga's rules at
$W$, $\beta$ at well-formed arguments, the strip rule (hypotheses that
are not well formed may be discarded) and number induction at every
body of the signature (\isn{gcalc\_sig\_nind}, rule
\isn{ir\_nat\_ind\_sig}); the bundle is \isn{rim\_kit}.  Every \rga
derivation embeds in such a calculus (\isn{rga\_embed}, by induction on
\rga's proof list, each \rga rule replayed by the calculus's rule of the
same name).  The interface
\isn{rim\_host} adds a guard $\mathit{adm}$ on erased types and a former
with five assumptions.

\begin{defi}[The generic host]
\label{lem:app-codes:rimhost}
The guard is stable under type substitution; the former satisfies
\isn{rim\_impS}; the former is $W$-well-formed when its expression
arguments are; \emph{introduction}: at an admissible datum $D$, from
$\Gamma \vdash x\,\mathsf N$, $\Gamma \vdash x'\,\mathsf N$, $\Gamma
\vdash w\,\mathsf N$, $\Gamma \vdash e\,\mathsf N$ for every slot $e$, and
$\mathsf{hyp}_D(\mathrm{id}, \vec e; x, x', w), \Gamma \vdash b$, infer
$\Gamma \vdash \mathsf{imp}(D, x, x', w, \vec e, b)$; \emph{elimination}:
from $\Gamma \vdash \mathsf{imp}(D, x, x', w, \vec e, b)$, $\Gamma \vdash
\mathsf{hyp}_D(\mathrm{id}, \vec e; x, x', w)$ and $W\,b$, infer $\Gamma
\vdash b$.
\isastmt{rim-host-axioms-def}
\thmnames{\isn{rim\_host\_axioms\_def}}{}
\end{defi}

\begin{defi}[The unguarded host]
\label{lem:app-codes:rimhosttop}
\isn{rim\_host\_top} has the same kit and a former with the substitution
law, the well-formedness law, introduction at every datum under the
same number premises, and elimination.
\isastmt{rim-host-top-axioms-def}
\thmnames{\isn{rim\_host\_top\_axioms\_def}}{}
\end{defi}

\noindent
Nothing else is assumed.  In particular nothing ties the former to
\rga's implication, and the host's formulas may use constants outside
\rga's syntax.  \isn{rim\_host\_top} is a sublocale of \isn{rim\_host} at
the trivial guard $\lambda\_.\,\mathrm{True}$ (the sublocale \isn{rimT};
each assumption is the corresponding one with the guard premise
dropped).

\paragraph{Related closings and genericity.}  Fix a host context
$\Theta$ and an erased context $\Delta$, a list of erased types.  An
environment $\rho$ is \emph{numeric at $\Theta$} (\isn{rim\_envN}) when
$\Theta \vdash e\,\mathsf N$ for every entry $e$.  Two closings are
\emph{related} at $\Theta$ over $\Delta$ (\isn{rim\_Rel}) when both
environments are numeric and, for every $i < |\Delta|$,
\[
  \Theta \vdash \per{\Delta_i}\bigl(\tau_{>i}, \rho;\;
     \Cc{\tau_i}{\rho},\, \Cc{\tau'_i}{\rho'}\bigr),
\]
with $\tau_{>i} = (j \mapsto \tau_{i+1+j})$: the entry's type is read at
the left closing.  A type $X$ over $\Delta$ is \emph{generic} in three
ways, each quantified over all $\Theta$, all closings and all codes $z,
z', z''$ with $\Theta \vdash z\,\mathsf N$ and so on (\isn{rim\_KTtr},
\isn{rim\_KTsy}, \isn{rim\_KTtt}, together \isn{rim\_KTb}):
\begin{itemize}
\item \emph{transport}: if the closings $(\tau, \rho)$ and $(\tau',
  \rho')$ are related and $\Theta \vdash \per{X}(\tau, \rho; z, z')$, then
  $\Theta \vdash \per{X}(\tau', \rho'; z, z')$;
\item \emph{symmetry} and \emph{transitivity} of $\per{X}(\tau, \rho;
  -, -)$ at every closing related to itself.
\end{itemize}
Genericity as part of the type judgment is the predicate
\isn{rim\_KT}, by recursion on the type:
\[
\begin{array}{@{}l@{\;\ldef\;}l@{}}
  \mathrm{KT}(\Delta, \PiT{A}{B}) & \mathrm{KTb}(\Delta, \PiT{A}{B}) \land
     \mathit{adm}(A) \land \mathrm{KT}(\Delta, A) \land \mathrm{KT}(A :: \Delta, B),\\
  \mathrm{KT}(\Delta, \SigT{A}{B}) & \mathrm{KTb}(\Delta, \SigT{A}{B}) \land
     \mathrm{KT}(\Delta, A) \land \mathrm{KT}(A :: \Delta, B),\\
  \mathrm{KT}(\Delta, A + B) & \mathrm{KTb}(\Delta, A + B) \land
     \mathrm{KT}(\Delta, A) \land \mathrm{KT}(\Delta, B),\\
  \mathrm{KT}(\Delta, \IdT{A}{a}{b}) & \mathrm{KTb}(\Delta, \IdT{A}{a}{b}) \land
     \mathrm{KT}(\Delta, A) \land \mathrm{EG}(\Delta, a, A) \land \mathrm{EG}(\Delta, b, A),
\end{array}
\]
and $\mathrm{KTb}$ alone at the other types.  $\mathrm{EG}(\Delta, a,
A)$ (\isn{rim\_EG}) says that the codes of $a$ at any two related
closings are related at $A$.  A context is \emph{valid}
(\isn{rim\_KC}) when each entry satisfies $\mathrm{KT}$ over the entries
below it.  At a valid context, relatedness is symmetric and each
closing of a related pair is related to itself (\isn{rim\_Rel\_props},
by induction on $\Delta$ through $\mathrm{KTb}$ of each entry).

\paragraph{The five judgments.}  Over an erased context $\Delta$
(\isn{GMK\_K}):
\begin{itemize}
\item $\Delta$ \emph{valid} (\isn{rim\_sC}) is $\mathrm{KC}(\Delta)$;
\item $X$ \emph{a type} (\isn{rim\_sT}) is $\mathrm{KC}(\Delta) \land
  \mathrm{KT}(\Delta, X)$;
\item $X = Y$ (\isn{rim\_sTE}) is that both are types and, at every
  $\Theta$, related closings and numeric codes, $\Theta \vdash
  \per{X}(\tau, \rho; z, z')$ holds exactly when $\Theta \vdash
  \per{Y}(\tau', \rho'; z, z')$ does (\isn{rim\_TEq}, two implications);
\item $a = b : X$ (\isn{rim\_sEE}) is that $X$ is a type and, at every
  $\Theta$ and every pair of related closings, $\Theta \vdash
  \per{X}(\tau, \rho; \Cc{\tau a}{\rho}, \Cc{\tau' b}{\rho'})$;
\item $a : X$ (\isn{rim\_sE}) is $a = a : X$.
\end{itemize}
A source judgment $J$ \emph{holds} (\isn{rim\_holds}) when its erased
context is valid and its erased judgment holds in this sense; a
morphism $\Delta \Rightarrow \Gamma$ holds when each component is an
element of its substituted entry type.

\subsection{The kit at a signature}
\label{sec:app-codes:kit}

Every \rga derivation that the generic part uses enters through one
transfer.

\begin{lem}[Substitution transfer; classical, the conclusion a host derivation]
\label{lem:app-codes:via}
Let the hypotheses $a_1, \ldots, a_k$ be well formed for \rga, and
suppose that \rga derives $c$ at every context deriving $a_1, \ldots,
a_k$.  Let $t_0, \ldots, t_{m-1}$ satisfy $W$, and let $\sigma$ send
variable $i$ to $t_i$ for $i < m$ and fix the other variables
(\isn{rim\_sb}).  If the host derives $\sigma a_j$ at $\Gamma$ for every
$j$, it derives $\sigma c$ at $\Gamma$.
\thmnames{\isn{rim\_viaS}, \isn{rim\_viaE}}{}
\end{lem}

\noindent
\emph{Proof} (four steps).  (1) \rga derives $c$ from the finite set of
the $a_j$.  (2) That derivation embeds in the host (\isn{rga\_embed}).  (3) The calculus's simultaneous
substitution (\isn{ir\_subf}) at the $W$-terms $t_i$ moves it to $\{\sigma
a_j\} \vdash \sigma c$, and weakening adds $\Gamma$.  (4) Cut against
the derived $\sigma a_j$ (\isn{rim\_cut\_list}).  \isn{rim\_viaE} is the
form with an environment: the variables below $|\rho|$ go to the entries
of $\rho$, each with its number premise.  \qed

\noindent
Every machine law listed in Appendix~\ref{sec:app-codes:defs} is stated
in \isn{GMK\_Kit} and proved by this four-step script from one mechanized
\rga fact, the same fact at variables.  Where the \rga fact is stated
for every data type of the data fragment, as saturation, symmetry and
transitivity of \isn{dper} are (\isn{df\_sat}, \isn{df\_sym},
\isn{df\_trans}), the script uses it at $\NT$ (\isn{DN}).  The
witnessed forms at positive types live there too: the matrix implies
the relation (\isn{rim\_matP\_I}), and the relation gives an existential
witness of the matrix, one code (\isn{rim\_matP\_E}; at $\Sigma$, $+$ and
identity the component witnesses are packed into one by \isn{rim\_pack}).

\subsection{The generic soundness theorem}
\label{sec:app-codes:generic}

\begin{thm}[Generic reading; classical, each relation instance a host derivation]
\label{lem:app-codes:soundG}
In every host of \isn{rim\_host}, let $j$ be a guard on source types
such that $j(A)$ implies $\mathit{adm}(\er{A})$ for every $A$.  If the
guard-parametric calculus $\Mg{j}$ (\isn{gml\_derGF}~$j$~$n$, at either
value of the flag $n$ for the natural-number rules) derives $J$ over a
context valid for $\Mg{j}$ (\isn{gmk\_vctxGF}: every entry a derivable
type of $\Mg{j}$ over the entries below), then $J$ holds in the reading.
\thmnames{\isn{rim\_host.rim\_soundG}}{}
\end{thm}

\begin{thm}[Generic reading of the full calculus; classical, each relation instance a host derivation]
\label{lem:app-codes:soundT}
In every host of \isn{rim\_host\_top}, every judgment derivable in $\Mc$
over a context valid in $\Mc$ (\isn{gms\_gml\_vctx}) holds in the
reading, with products over every domain.
\thmnames{\isn{rim\_host\_top.rim\_soundT}}{}
\end{thm}

\noindent
\cref{lem:app-codes:soundT} is the theorem that the instances in a host
with arithmetic totality (\isn{gma\_soundT\_top},
Appendix~\ref{sec:app-codes:guards}) and in the host $\rgaRIM$
(\isn{grk\_soundT}, Appendix~\ref{sec:app-rimp}) instantiate.

\paragraph{Proof of \cref{lem:app-codes:soundT}.}  At the trivial guard
the guard-parametric calculus is $\Mc$ (\isn{gml\_derGF\_True},
\cref{thm:tk-guard}: two rule inductions, each rule of one calculus a
rule of the other).  So $J$ and the context's validity transfer to
$\Mg{\lambda\_.\mathrm{True}}$, and \cref{lem:app-codes:soundG} at the
sublocale \isn{rimT} applies.  \qed

\paragraph{The theorem in standard form.}  For an equality of elements,
\cref{lem:app-codes:soundG} is the fundamental lemma of a logical relation:
\[
  \Gamma \vdash_{\Mg{j}} a = b : A
  \quad\Longrightarrow\quad
  \text{for all } \Theta \text{ and all } (\tau, \rho) \sim_{\Theta,\Gamma}
  (\tau', \rho'):\quad
  \Theta \vdash \per{\er{A}}\bigl(\tau, \rho;\ \Cc{\tau\er{a}}{\rho},\
  \Cc{\tau'\er{b}}{\rho'}\bigr),
\]
where $\sim_{\Theta,\Gamma}$ is relatedness of closings at the host context
$\Theta$ over the erased context (\isn{rim\_Rel}), the relation is read at the
left closing, and $\vdash$ on the right is the host's derivability.  This is
the clause \isn{rim\_sEE} of the five judgments of
Appendix~\ref{sec:app-codes:defs}; the other judgment forms hold in the
corresponding senses (\isn{rim\_holds}), and the context is valid.  The
quantification over $\Theta$ makes the relation resemble a Kripke-style
logical relation, with host contexts as worlds (an analogy).

\paragraph{Proof of \cref{lem:app-codes:soundG}: structure (structured
sketch).}  The proof has two layers.  The \emph{outer layer} is the second
semantic layer, that of the comparison with Smith's rules (\isn{GMS\_Gen},
\isn{GMS\_Form} in session \isn{GML\_Smith}; its reading is described in
Appendix~\ref{sec:app-types:smith}).  It reads a
source judgment through all pairs of substitutions into an abstract
\emph{target}, the locale \isn{gms\_tgt}, whose judgments are
parameters.  The \emph{inner layer} is the target given by the five
judgments of Appendix~\ref{sec:app-codes:defs}, which themselves
quantify over host contexts and related closings.
\begin{enumerate}
\item \emph{Monotonicity.}  The calculus and context validity are
  monotone in the guard (\isn{gml\_derGF\_mono}, \isn{gmk\_vctxGF\_mono}),
  so $J$ is derivable at the widest guard $A \mapsto \mathit{adm}(\er{A})$.
\item \emph{The target interface.}  The five judgments satisfy every
  assumption of \isn{gms\_tgt} and its source extension \isn{gms\_psig}
  (\isn{rim\_tgt\_holds}, \isn{rim\_psig\_holds}, theory \isn{GMK\_K}),
  and of the six former locales: the guarded product locale
  \isn{gms\_xpiG} of \isn{GMK\_XPi} with target guard $\mathit{adm}$ and
  source guard $\mathit{adm} \circ \er{-}$ (\isn{rim\_xpiG\_holds}), and
  the locales of $\Sigma$, $+$, identity, the finite types and
  the natural numbers (\isn{rim\_xsg\_holds}, \isn{rim\_xpl\_holds},
  \isn{rim\_xid\_holds}, \isn{rim\_xfin\_holds}, \isn{rim\_xnat\_holds}).
  Together this is \isn{rim\_xallG\_holds}, so \isn{rim\_host} is a
  sublocale of \isn{gmk\_srcG} (the sublocale \isn{rimG}).
\item \emph{The rule induction.}  Inside \isn{gmk\_srcG}, the derived
  source rules of the outer layer (\isn{gms\_i\_X} of \isn{GMS\_Gen} and
  \isn{GMS\_Form}, and the copies \isn{gms\_g\_X} of \isn{GMK\_XPi} of
  all eight product rules, six of them carrying the guard premise and
  \isn{gms\_g\_appE}, \isn{gms\_g\_appEq} unguarded) are the assumptions of
  the guarded rule locale \isn{gml\_rulesG} (\isn{gmk\_srcG\_rulesG}).
  \isn{gml\_soundG} (theory \isn{GMK\_Syntax}, generated) is rule
  induction over \isn{gml\_derGF}: every derivable judgment satisfies
  \isn{gml\_gholds}.  The motive, written out for the four judgment
  forms over a source context $\Gamma$, is
  \[
  \begin{array}{@{}r@{\;}l@{}}
    \Gamma \vdash A\ \mathsf{type}: &
      \forall \Delta\,\tau\,\tau'.\ M(\Delta, \tau, \tau', \Gamma) \to
      \mathrm{sT}(\Delta, \tau\er{A}) \land \mathrm{sTE}(\Delta, \tau\er{A}, \tau'\er{A}),\\
    \Gamma \vdash a : A: &
      \Gamma \vdash A\ \mathsf{type} \land
      \forall \Delta\,\tau\,\tau'.\ M(\ldots) \to
      \mathrm{sE}(\Delta, \tau\er{a}, \tau\er{A}) \land
      \mathrm{sEE}(\Delta, \tau\er{a}, \tau'\er{a}, \tau\er{A}),
  \end{array}
  \]
  and likewise for the two equality forms and for morphisms
  (\isn{gms\_iTy}, \isn{gms\_iEl}, \isn{gms\_iTyEq}, \isn{gms\_iElEq},
  \isn{gms\_iMor}).  Here $\Delta$ is an erased context, $\tau, \tau'$
  are substitutions of erased objects, and $M(\Delta, \tau, \tau',
  \Gamma)$ (\isn{gms\_MEq}, through \isn{gms\_MS}) says that $\Delta$ is
  valid and, at each entry of $\Gamma$, the entry type read at $\tau$
  and read at $\tau'$ are both types, the components of $\tau$ and
  $\tau'$ are elements of the entry type read at their own
  substitution, and the two components are related ($\mathrm{sEE}$) at
  the entry type read at either substitution.  Each of the 65 cases is
  closed by the corresponding assumption of \isn{gml\_rulesG}.
\item \emph{Closing the induction.}  A context valid for the calculus is
  valid for the readings (\isn{gmk\_srcG\_iCtx}), and at a valid context
  the readings at the identity substitution of the erased context give
  the target judgments themselves (\isn{gms\_read\_Ty},
  \isn{gms\_read\_El} and their twins in \isn{GMS\_Gen});
  \isn{gmk\_srcG\_read} assembles this, and a case split on $J$ gives
  \isn{rim\_holds}.
\end{enumerate}
The work is in step~2.  The cases of the induction and the target
lemmas that close them are:
\begin{itemize}
\item the 22 general rules of the calculus: hyp; the six equality rules
  tyRefl, tySym, tyTrans, elRefl, elSym, elTrans; conv and convEq; the
  five morphism rules morEmp, morId, morWk, morExt, morComp; the four
  substitution rules subTy, subTyEq, subEl, subElEq; and eqSubTy,
  eqSubEl, eqMorTy, eqMorEl.  Each is closed by the derived source rule
  \isn{gms\_i\_X} of \isn{GMS\_Gen} of the same name (\isn{gms\_i\_hyp},
  \ldots, \isn{gms\_i\_eqMorEl}), which rests on the target lemmas of
  the interface \isn{gms\_tgt}: context formation \isn{rim\_s\_emp},
  \isn{rim\_s\_ext}; the variable rule \isn{rim\_s\_var}; weakening
  \isn{rim\_sT\_wk}, \isn{rim\_s\_wkTE}, \isn{rim\_s\_wkE},
  \isn{rim\_s\_wkEE}; the equality lemmas \isn{rim\_s\_tyRefl} to
  \isn{rim\_s\_elTrans}; conversion \isn{rim\_s\_conv},
  \isn{rim\_s\_convEq}; substitution at the last variable
  \isn{rim\_s\_subTy}, \isn{rim\_s\_subTyEq}.  The substantial target
  lemma is \isn{rim\_KT\_sub}, used by weakening and substitution:
  genericity over $\Delta'$ passes to the substituted type over $\Delta$
  along a substitution $\sigma$ that sends related closings over
  $\Delta$ to related closings over $\Delta'$ (\isn{rim\_SubR}; the
  instances are weakening, \isn{rim\_SubR\_wk}, and instantiation at an
  element, \isn{rim\_SubR\_inst}), by induction on the type with
  \isn{rim\_KTb\_sub} and \isn{rim\_EG\_sub} at each node;
\item the eight product rules: \isn{rim\_s\_piF}, \isn{rim\_s\_piEq},
  \isn{rim\_s\_lamI}, \isn{rim\_s\_lamEq}, \isn{rim\_s\_appE},
  \isn{rim\_s\_appEq}, \isn{rim\_s\_beta}, \isn{rim\_s\_eta}
  (\isn{GMK\_FPi}; Appendix~\ref{sec:app-codes:pi});
\item the seven $\Sigma$ rules, the ten rules of $+$, the five identity
  rules and the five rules of the finite types (\isn{GMK\_FSg},
  \isn{GMK\_FPl}, \isn{GMK\_FId}, \isn{GMK\_FFin};
  Appendix~\ref{sec:app-codes:other});
\item the eight rules of the natural numbers (\isn{GMK\_FNat};
  Appendix~\ref{sec:app-codes:rec}).
\end{itemize}
The guard premise $j(A)$ of the six guarded product rules reaches the
target through \isn{xg\_j\_adm}: $j(A)$ gives $\mathit{adm}(\er{A})$ by
hypothesis, and $\mathit{adm}(\tau\er{A})$ by \isn{adm\_sub}.  The
application rules and the eliminators carry no guard: a product's
domain was admitted when the product's genericity was established, and
$\mathrm{KT}$ carries that admission hereditarily.

\subsection{The product clause and its rules}
\label{sec:app-codes:pi}

Write $\Theta_3$ for the context $v_0\,\mathsf N, \uparrow(v_0\,\mathsf N,
\uparrow(v_0\,\mathsf N, \uparrow\Theta))$ (\isn{rim\_ctx3}), and $\rho_3$,
$z_3$ for $\rho$ and $z$ lifted by three.  At $\Theta_3$ the variables
$v_2, v_1, v_0$ are numbers (\isn{rim\_ctx3\_v}), and $\Theta \vdash
\varphi$ gives $\Theta_3 \vdash \varphi_3$ (\isn{rim\_ctx3\_L}).  All
lemmas of this subsection are classical statements whose conclusions
are host derivations.

\begin{lem}[Introduction]
\label{lem:app-codes:piI}
If $\mathit{adm}(A)$, $\rho$ is numeric at $\Theta$, and
\[
  \mathsf{hyp}_A(\tau, \rho_3; v_2, v_1, v_0), \Theta_3 \vdash
  \per{B}(\tau^{+}, v_2 :: \rho_3; \cmapp{z_3}{v_2}, \cmapp{z'_3}{v_1}),
\]
then $\Theta \vdash \per{\PiT{A}{B}}(\tau, \rho; z, z')$.
\thmnames{\isn{rim\_pi\_I}}{}
\end{lem}

\noindent
\emph{Proof.}
\begin{enumerate}
\item $\rho_3$ is numeric at $\Theta_3$ (\isn{rim\_envN\_L}), so every
  slot $\rho_3[U(\tau A)_i]$ is a number there (\isn{rim\_lk\_N}).
\item By \cref{lem:app-codes:decode} the premise's hypothesis is
  $\mathsf{hyp}_{D_c(\tau A)}(\mathrm{id}, \vec\rho_{3,A}; v_2, v_1, v_0)$.
\item $\mathit{adm}(D_c(\tau A))$ follows from $\mathit{adm}(A)$
  (\isn{rim\_adm\_Dc}: the datum is a substitution instance of $A$).
\item The former's introduction rule \isn{imp\_I} at $\Theta_3$, with the
  number premises of $v_2, v_1, v_0$ and of the slots, gives the
  instance of the former at $\Theta_3$.
\item Three universal introductions (\isn{rim\_allqI}) close the
  clause.  \qed
\end{enumerate}

\begin{lem}[Instantiation, application, elimination]
\label{lem:app-codes:piE}
Let $\Theta \vdash \per{\PiT{A}{B}}(\tau, \rho; z, z')$, $\rho$ numeric,
and $z, z', x, x'$ numbers at $\Theta$.
\begin{enumerate}
\item If $\Theta \vdash w\,\mathsf N$ and $\Theta \vdash \mathsf{hyp}_A(\tau,
  \rho; x, x', w)$, then $\Theta \vdash \per{B}(\tau^{+}, x :: \rho;
  \cmapp{z}{x}, \cmapp{z'}{x'})$ (\isn{rim\_pi\_app}).
\item If $\Theta \vdash \per{A}(\tau, \rho; x, x')$, the same conclusion
  holds, at every domain $A$, positive or not (\isn{rim\_pi\_E}).
\end{enumerate}
\thmnames{\isn{rim\_pi\_inst}, \isn{rim\_pi\_app}, \isn{rim\_pi\_E}}{}
\end{lem}

\noindent
\emph{Proof.}  (1)  Three universal eliminations at $x$, $x'$, $w$, with
the substitution law of the former to move the instances through the
binders (\isn{rim\_pi\_bsub1} to \isn{rim\_pi\_bsub3}), give the former
at $(x, x', w)$ (\isn{rim\_pi\_inst}).  Decoding turns the premise into
the hypothesis at the canonical datum.  The body is $W$-well-formed
(\isn{rim\_per\_W} with the former's well-formedness law), and the
former's elimination rule \isn{imp\_E} gives the body.

(2)  If $A$ is not positive, the hypothesis is $\per{A}(\tau, \rho; x,
x')$ itself, and part~(1) applies at $w = \mathbf 0$.  If $A$ is
positive, the relation gives an existential witness of the matrix
(\isn{rim\_matP\_E}).  Eliminate it: at the context $T = M, v_0\,\mathsf
N, \uparrow\Theta$, with $M$ the matrix at the lifted codes and the
witness $v_0$, the matrix is a hypothesis and so is
$\mathsf{hyp}_A$; the product clause lifts to $T$ (\isn{rim\_per\_lift});
part~(1) at $T$ gives the codomain's relation lifted; and the
existential elimination (\isn{rim\_exqE}) returns it to $\Theta$.  \qed

\noindent
So the elimination uses no guard and no decision: at a positive domain
the matrix is extracted from the domain's relation, and at any other
domain the relation is the hypothesis.  Every other product rule is a
combination of \cref{lem:app-codes:piI,lem:app-codes:piE} with
genericity and saturation.

\begin{lem}[Genericity of products]
\label{lem:app-codes:piKT}
If $\Delta$ is valid, $\mathrm{KTb}(\Delta, A)$, $\mathrm{KTb}(A ::
\Delta, B)$ and $\mathit{adm}(A)$, then $\mathrm{KTb}(\Delta,
\PiT{A}{B})$.  Hence \isn{rim\_s\_piF}: if $\mathit{adm}(A)$, $A$ is a
type over $\Delta$ and $B$ a type over $A :: \Delta$, then $\PiT{A}{B}$
is a type over $\Delta$.
\thmnames{\isn{rim\_piF\_tr}, \isn{rim\_piF\_sy}, \isn{rim\_piF\_tt}, \isn{rim\_KTb\_Pi}}{}
\end{lem}

\noindent
\emph{Proof of transport} (\isn{rim\_piF\_tr}), the worked case.  Let
$(\tau, \rho)$ and $(\tau', \rho')$ be related at $\Theta$ over $\Delta$
and $\Theta \vdash \per{\PiT{A}{B}}(\tau, \rho; z, z')$.  The goal is the
clause at $(\tau', \rho')$; apply \cref{lem:app-codes:piI} at the right
closing.  Let $H = \mathsf{hyp}_A(\tau', \rho'_3; v_2, v_1, v_0)$ and $T =
H, \Theta_3$.
\begin{enumerate}
\item Lifting by three preserves relatedness (\isn{rim\_Rel\_L}), and at
  a valid context relatedness is symmetric and reflexive on each side:
  so $(\tau', \rho'_3)$ and $(\tau, \rho_3)$ are related at $T$, and
  $(\tau, \rho_3)$ is related to itself.
\item The hypothesis $H$ gives $\per{A}(\tau', \rho'_3; v_2, v_1)$
  (\isn{rim\_hyp\_per}, through the witnessed matrix at a positive
  domain), and transport of $A$ back to the left closing gives
  $\per{A}(\tau, \rho_3; v_2, v_1)$.
\item The product clause lifts to $T$.  Elimination
  (\cref{lem:app-codes:piE}(2)) at $v_2, v_1$ gives $\per{B}(\tau^{+}, v_2
  :: \rho_3; \cmapp{z_3}{v_2}, \cmapp{z'_3}{v_1})$.
\item Reflexivity of $A$ at the left closing (\isn{rim\_KTb\_refl}, from
  symmetry and transitivity) gives $\per{A}(\tau, \rho_3; v_2, v_2)$.
  Hence the extended closings $(\tau^{+}, v_2 :: \rho_3)$ and
  $(\tau'^{+}, v_2 :: \rho'_3)$ are related at $T$ over $A :: \Delta$
  (\isn{rim\_Rel\_up}: the new entry's codes are $\Cc{v_0}{v_2 :: -} =
  v_2$ on both sides, and its type is read at the left closing).
\item Transport of $B$ along these closings gives $\per{B}(\tau'^{+},
  v_2 :: \rho'_3; \cmapp{z_3}{v_2}, \cmapp{z'_3}{v_1})$, the premise of
  \cref{lem:app-codes:piI}.  \qed
\end{enumerate}
\noindent
\emph{Symmetry and transitivity} follow the same pattern at a closing
related to itself.  Symmetry eliminates the clause at the swapped pair
$(v_1, v_2)$, extends the closing by $v_1$, applies the symmetry of
$B$, and moves from the entry $v_1$ to $v_2$ by transport of $B$ along
the closings extended by $v_1$ and by $v_2$, related by the symmetric
instance of the domain relation.  Transitivity eliminates the two
clauses at $(v_2, v_2)$ and at $(v_2, v_1)$ and applies the transitivity
of $B$ at the closing extended by $v_2$.  In each case the conclusion
uses \cref{lem:app-codes:piI}, and so $\mathit{adm}(A)$: genericity of
a product is established only at an admitted domain, which is why
$\mathrm{KT}$ records $\mathit{adm}$.  The type-equality rule
\isn{rim\_s\_piEq} has as premise that both domains are admitted, and moves genericity
between two contexts whose relatedness implies each other's
(\isn{rim\_RelEq}, \isn{rim\_KT\_RelEq}).

\begin{lem}[Abstraction]
\label{lem:app-codes:lam}
If $y = y' : B$ over $A :: \Delta$ and $\PiT{A}{B}$ is a type over
$\Delta$, then $\lambda y = \lambda y' : \PiT{A}{B}$ over $\Delta$.
\thmnames{\isn{rim\_s\_lamEq}, \isn{rim\_s\_lamI}}{}
\end{lem}

\noindent
\emph{Proof.}  Fix related closings at $\Theta$.  The type gives
$\mathit{adm}(A)$, $\mathrm{KT}(\Delta, A)$ and $\mathrm{KT}(A :: \Delta,
B)$.  Let $L = \Cc{\tau(\lambda y)}{\rho}$, $L' = \Cc{\tau'(\lambda
y')}{\rho'}$; apply \cref{lem:app-codes:piI} with $H = \mathsf{hyp}_A(\tau,
\rho_3; v_2, v_1, v_0)$ and $T = H, \Theta_3$.
\begin{enumerate}
\item As in \cref{lem:app-codes:piKT}, $H$ gives $\per{A}(\tau, \rho_3;
  v_2, v_1)$ and, by reflexivity, $\per{A}(\tau, \rho_3; v_2, v_2)$.
\item So the closings extended by $v_2$ on the left and $v_1$ on the
  right are related over $A :: \Delta$, and the closing extended by
  $v_2$ on both sides is related to itself (\isn{rim\_Rel\_up}).
\item The premise at the first pair gives $\per{B}(\tau^{+}, v_2 ::
  \rho_3; B_c, B'_c)$ with $B_c = \Cc{\tau^{+}y}{v_2 :: \rho_3}$ and $B'_c =
  \Cc{\tau'^{+}y'}{v_1 :: \rho'_3}$.
\item Closure $\beta$ (\isn{rim\_gmk\_beta}) gives
  $\mathsf{Jn}(\cmapp{L_3}{v_2}, B_c)$ and $\mathsf{Jn}(\cmapp{L'_3}{v_1},
  B'_c)$.
\item Saturation (\cref{lem:app-codes:sat}) at the reflexive closing of
  step~2 moves the relation from $(B_c, B'_c)$ to $(\cmapp{L_3}{v_2},
  \cmapp{L'_3}{v_1})$, the premise of \cref{lem:app-codes:piI}.  \qed
\end{enumerate}

\begin{lem}[Application]
\label{lem:app-codes:app}
If $w = w' : \PiT{X}{Y}$ and $x = x' : X$ over $\Delta$, and $Y[x]$ is a
type over $\Delta$, then $w\,x = w'\,x' : Y[x]$ over $\Delta$.
\thmnames{\isn{rim\_s\_appEq}, \isn{rim\_s\_appE}}{}
\end{lem}

\noindent
\emph{Proof.}  Fix related closings at $\Theta$; write $X_c, X'_c, W_c,
W'_c$ for the four codes.  By reflexivity of the context
(\isn{rim\_Rel\_reflL}) the left closing is related to itself.
\begin{enumerate}
\item The premise at $x$ gives $\per{X}(\tau, \rho; X_c, X'_c)$, and
  reflexivity of $X$ gives $\per{X}(\tau, \rho; X_c, X_c)$.
\item Elimination (\cref{lem:app-codes:piE}(2)) gives
  $\per{Y}(\tau^{+}, X_c :: \rho; \cmapp{W_c}{X_c}, \cmapp{W'_c}{X'_c})$.
\item The closing $(\tau^{+}, X_c :: \rho)$ is related to $(\tau x ::
  \tau, \rho)$, the closing whose head object is $\tau x$
  (\isn{rim\_Rel\_inst}, from step~1).
\item Transport of $Y$ moves the relation of step~2 to that closing, and
  \isn{rim\_per\_inst} identifies the relation at $Y$ under $\tau x ::
  \tau$ with the relation at $Y[x]$ under $\tau$.  The code of $w\,x$ is
  $\cmapp{W_c}{X_c}$ (\isn{gmkC\_app}).  \qed
\end{enumerate}

\noindent
The remaining product rules are closed as follows.  $\beta$
(\isn{rim\_s\_beta}): closure $\beta$ at the argument's code, saturation
at the closing extended by that code, and transport to the closing with
the argument as head object (\isn{rim\_Rel\_inst}).  $\eta$
(\isn{rim\_s\_eta}): \cref{lem:app-codes:piI}, elimination of the given
element at $(v_2, v_1)$, closure $\beta$ at the $\eta$-expanded code,
whose body is the given code applied to $v_2$ after a renaming
(\isn{gmkC\_Suc}), and saturation.  Formation and its equality:
\cref{lem:app-codes:piKT}.  \isn{rim\_xpiG\_holds} collects the eight.

\subsection{Saturation}
\label{sec:app-codes:satsec}

\begin{lem}[Saturation; classical, the conclusion a host derivation]
\label{lem:app-codes:sat}
If $\mathrm{KT}(\Delta, X)$, the closing $(\tau, \rho)$ is related to
itself at $\Theta$ over $\Delta$, $\Theta \vdash \mathsf{Jn}(y, z)$,
$\Theta \vdash \mathsf{Jn}(y', z')$, $\Theta \vdash \per{X}(\tau, \rho;
z, z')$, and $y, y', z, z'$ are numbers at $\Theta$, then $\Theta \vdash
\per{X}(\tau, \rho; y, y')$.
\thmnames{\isn{rim\_sat}}{}
\end{lem}

\noindent
\emph{Proof.}  Induction on $X$ (\isn{gmk\_ty\_induct}), with the
motive: for every $\Delta, \Theta, \tau, \rho, y, y', z, z'$, the
displayed implication.  The motive generalizes over all these, because
the product and $\Sigma$ cases call the hypothesis at other contexts and
environments.
\begin{itemize}
\item $\NT$: \isn{rim\_df\_sat}.
\item $\Fin{m}$: eliminate the existential of the relation; transport
  the two values by \isn{rim\_df\_jn\_val}; reintroduce the existential
  at the same witness.
\item Identity: the index part is unchanged; the two values $0$ move by
  \isn{rim\_df\_jn\_val}.
\item $+$: disjunction elimination; in each branch the tag values move
  by \isn{rim\_df\_jn\_val} along the joinability of the first
  projections, and the payload by the hypothesis along that of the
  second projections.
\item $\Sigma$, worked in full.  The relation at $(z, z')$ is
  $\per{A}(\tau, \rho; P_0z, P_0z') \land \per{B}(\tau^{+}, P_0z :: \rho;
  P_1z, P_1z')$.  Joinability passes to the projections
  (\isn{rim\_df\_jn\_P0}, \isn{rim\_df\_jn\_P1}).  The difficulty is
  that the second conjunct's environment, $P_0z :: \rho$, must become
  $P_0y :: \rho$.
  \begin{enumerate}
  \item The hypothesis at $A$ gives $\per{A}(P_0y, P_0y')$ and, with
    $\mathsf{Jn}(P_0z', P_0z')$ (reflexivity), $\per{A}(P_0y, P_0z')$.
  \item Symmetry gives $\per{A}(P_0z', P_0y)$, and transitivity with
    $\per{A}(P_0z, P_0z')$ gives $\per{A}(P_0z, P_0y)$.
  \item So the closings $(\tau^{+}, P_0z :: \rho)$ and $(\tau^{+}, P_0y ::
    \rho)$ are related over $A :: \Delta$ (\isn{rim\_Rel\_up}), and
    transport of $B$ gives $\per{B}(\tau^{+}, P_0y :: \rho; P_1z,
    P_1z')$.
  \item Reflexivity of $A$ at $P_0y$ makes $(\tau^{+}, P_0y :: \rho)$
    related to itself, and the hypothesis at $B$ along $\mathsf{Jn}(P_1y,
    P_1z)$, $\mathsf{Jn}(P_1y', P_1z')$ gives $\per{B}(\tau^{+}, P_0y ::
    \rho; P_1y, P_1y')$.
  \item Conjunction introduction closes the case.
  \end{enumerate}
\item $\Pi$: by \cref{lem:app-codes:piI}, with $\mathit{adm}(A)$ from
  $\mathrm{KT}$.  Let $H = \mathsf{hyp}_A(\tau, \rho_3; v_2, v_1, v_0)$
  and $T = H, \Theta_3$.  The given relation lifts to $T$, and
  application at the hypothesis $H$ (\cref{lem:app-codes:piE}(1),
  \isn{rim\_pi\_app}) gives the codomain at $(\cmapp{z_3}{v_2},
  \cmapp{z'_3}{v_1})$.  $H$ gives $\per{A}(\tau, \rho_3; v_2, v_1)$
  (\isn{rim\_hyp\_per}), and reflexivity of $A$ gives $\per{A}(\tau,
  \rho_3; v_2, v_2)$, so the closing extended by $v_2$ is related to
  itself (\isn{rim\_Rel\_up}).  Joinability passes to applications at
  $v_2$ and $v_1$ (\isn{rim\_df\_jn\_app}), and the hypothesis at $B$, at
  that closing, gives the codomain at $(\cmapp{y_3}{v_2},
  \cmapp{y'_3}{v_1})$.
\item $\UT$ and $\TdT{a}$: the relation is $0 = \Sx\,0$ on both sides.
  \qed
\end{itemize}

\subsection{The recursor}
\label{sec:app-codes:rec}

The recursor is read at an arbitrary motive, including function-valued
ones, by number induction in the host at a fresh variable.  Let the
motive $Z$ be a type over $\NT :: \Delta$, and write $Z^{\Sx} =
Z[\Sx\,v_1/v_0, v_{i+2}/v_{i+1}]$ (\isn{rim\_ZSuc}), the motive at the
successor over $Z :: \NT :: \Delta$.  For a related pair of closings, let
$Y = \Cc{\tau y}{\rho}$, $S = \Cc{\tau(\lambda\lambda z)}{\rho}$, and $Y',
S'$ their right-hand twins.

\begin{lem}[The induction along the numerals; classical, the conclusion a host derivation]
\label{lem:app-codes:recP}
Let $\Delta$ be valid, $\mathrm{KT}(\NT :: \Delta, Z)$, $(\tau, \rho)$
and $(\tau', \rho')$ related at $\Theta$ over $\Delta$, $y = y' : Z[0]$
over $\Delta$, $z = z' : Z^{\Sx}$ over $Z :: \NT :: \Delta$, and $\Theta
\vdash n\,\mathsf N$.  Then
\[
  \Theta \vdash M(n), \qquad
  M(m) \;\ldef\; \per{Z}\bigl(\tau^{+}, \hat m :: \rho;\;
     \mathsf{Rc}(\hat m, Y, S),\, \mathsf{Rc}(\hat m, Y', S')\bigr).
\]
\thmnames{\isn{rim\_recP}}{}
\end{lem}

\noindent
$M(m)$ is a single host formula: the relation reads only the left
closing, and the right closing enters through the codes $Y', S'$.

\noindent
\emph{Proof.}
\begin{enumerate}
\item \emph{A fresh variable.}  Choose $i$ not free in $\Theta$ and fresh
  for every entry of $\rho$, $\rho'$ and for $Y, S, Y', S'$
  (\isn{fresh\_tower}).  Then $[i := a]M(v_i) = M(a)$ for every $a$, by
  the single-substitution law (\isn{rim\_per\_sub1}) and the freshness of
  the codes, and $M(v_i)$ is $W$-well-formed.
\item \emph{Base}, $\Theta \vdash M(\mathbf 0)$.  The premise at $y$ gives
  $\per{Z}(\mathbf 0 :: \tau, \rho; Y, Y')$ (\isn{rim\_per\_inst}).  The
  closing whose head object is the syntactic zero, $(\mathbf 0 :: \tau,
  \rho)$, is related to
  $(\tau^{+}, \widehat{\mathbf 0} :: \rho)$ over $\NT :: \Delta$, since
  the head entry's codes are the numeral code of $0$ on both sides
  (\isn{gmkC\_zero}, \isn{gmkC\_var}) and $\per{\NT}$ relates it to
  itself.  Transport of $Z$ moves the relation to $(\tau^{+},
  \widehat{\mathbf 0} :: \rho)$.  Saturation (\cref{lem:app-codes:sat})
  along the zero row $\mathsf{Jn}(\mathsf{Rc}(\widehat{\mathbf 0}, Y,
  S), Y)$ (\isn{rim\_cm\_jn\_rec0}) and its twin gives $M(\mathbf 0)$.
\item \emph{Step}, $v_i\,\mathsf N, M(v_i), \Theta \vdash M(\Sx\,v_i)$.
  Let $T$ be this context, $m = v_i$, $b = \mathsf{Rc}(\hat m, Y,
  S)$ and $b'$ its twin.
  \begin{enumerate}
  \item The closings extended by $\hat m$ on both sides are related
    over $\NT :: \Delta$ at $T$; \emph{the induction hypothesis $M(m)$
    is the relation of the motive at the codes $b, b'$}, so the closings
    extended further by $b$ and $b'$ are related over $Z :: \NT ::
    \Delta$ (\isn{rim\_Rel\_up}).
  \item The premise at $z$ at these closings gives $\per{Z^{\Sx}}$ at the
    codes $Z_c = \Cc{\tau^{++}z}{b :: \hat m :: \rho}$ and its twin
    $Z'_c$; \isn{rim\_per\_ZSuc} rewrites it as $\per{Z}$ at the closing
    whose head is $\Sx\,v_1$.
  \item \emph{Moving the index.}  The machine computes
    $\Val(\cmapp{\mathrm{succ}}{\hat m}, \Sx\,m)$ and $\Val(\widehat{\Sx
    m}, \Sx\,m)$ (\isn{rim\_cm\_val\_suc}, \isn{rim\_cm\_val\_num}), so
    $\per{\NT}$ relates the code of the successor at $\hat m$ to the
    numeral code of $\Sx\,m$.  Hence the closing with head $\Sx\,v_1$ is
    related to $(\tau^{+}, \widehat{\Sx m} :: \rho)$
    (\isn{rim\_Rel\_NatCons}), and transport of $Z$ gives $\per{Z}(\tau^{+},
    \widehat{\Sx m} :: \rho; Z_c, Z'_c)$.
  \item \emph{The machine rows.}  The successor row
    $\mathsf{Jn}(\mathsf{Rc}(\widehat{\Sx m}, Y, S),
    \cmapp{\cmapp{S}{\hat m}}{b})$ (\isn{rim\_cm\_jn\_recS}), closure
    $\beta$ twice ($S$ is the closure of $\lambda\lambda z$:
    \isn{rim\_gmk\_beta} at $\hat m$, then at $b$), joinability
    under application (\isn{rim\_df\_jn\_app}) and transitivity
    (\isn{rim\_df\_jn\_trans}) give $\mathsf{Jn}(\mathsf{Rc}(\widehat{\Sx m},
    Y, S), Z_c)$ and its twin.
  \item Saturation along these at the closing $(\tau^{+}, \widehat{\Sx
    m} :: \rho)$, related to itself, gives $M(\Sx\,m)$.
  \end{enumerate}
\item \emph{Induction.}  The signature's number induction
  \isn{ir\_nat\_ind\_sig} at the body $M(v_i)$, with the base, the step,
  $\Theta \vdash n\,\mathsf N$ and $i$ not free in $\Theta$, gives
  $\Theta \vdash [i := n]M(v_i) = M(n)$.  \qed
\end{enumerate}

\begin{lem}[The recursor rule]
\label{lem:app-codes:recEq}
If $w = w' : \NT$, $y = y' : Z[0]$, $z = z' : Z^{\Sx}$ over $Z :: \NT ::
\Delta$, and $Z[w]$ is a type over $\Delta$, then $\recN(w, y, z) =
\recN(w', y', z') : Z[w]$ over $\Delta$.
\thmnames{\isn{rim\_s\_recEq}, \isn{rim\_s\_recE}}{}
\end{lem}

\noindent
\emph{Proof.}  $\mathrm{KT}(\NT :: \Delta, Z)$ is part of the validity
of the context of $z$ (\isn{rim\_KZ\_of\_ez}).  Fix related closings at
$\Theta$; the code of $\recN(w, y, z)$ is $\mathsf{Rc}(W_c, Y, S)$ with
$W_c = \Cc{\tau w}{\rho}$ (\isn{rim\_C\_subRec}).  The premise at $w$
gives $\exists v.\,\Val(W_c, v) \land \Val(W'_c, v)$.  Eliminate it: at
$T = (\Val(W_{c,1}, v_0) \land \Val(W'_{c,1}, v_0)), v_0\,\mathsf N,
\uparrow\Theta$, with everything lifted by one,
\begin{enumerate}
\item \cref{lem:app-codes:recP} at the open number $v_0$ gives the
  motive's relation at $(\mathsf{Rc}(\widehat{v_0}, Y, S),
  \mathsf{Rc}(\widehat{v_0}, Y', S'))$ under the closing $(\tau^{+},
  \widehat{v_0} :: \rho_1)$;
\item saturation along the value row
  $\mathsf{Jn}(\mathsf{Rc}(W_c, Y, S), \mathsf{Rc}(\widehat{v_0}, Y, S))$
  (\isn{rim\_cm\_jn\_recv}, from $\Val(W_c, v_0)$) and its twin moves the
  codes to $\mathsf{Rc}(W_c, Y, S)$ and $\mathsf{Rc}(W'_c, Y', S')$;
\item the closing $(\tau^{+}, \widehat{v_0} :: \rho_1)$ is related to
  $(\tau w :: \tau, \rho_1)$, since $\Val(\widehat{v_0}, v_0)$ and $\Val(W_c,
  v_0)$ give $\per{\NT}(\widehat{v_0}, W_c)$ (\isn{rim\_df\_perN\_I});
  transport of $Z$ and \isn{rim\_per\_inst} give the relation at $Z[w]$;
\item the existential elimination returns the lifted conclusion to
  $\Theta$.  \qed
\end{enumerate}

\noindent
The two computation rules are closed by the same machine rows:
\isn{rim\_s\_recBeta0} by \isn{rim\_cm\_jn\_rec0} and saturation.
\isn{rim\_s\_recBetaS} eliminates the existential of the scrutinee's
relation at $\NT$ at the open value $v_0$ and applies
\cref{lem:app-codes:recP} at $v_0$ for the inner recursor.  A first
saturation moves the right twin of the inner recursor along the
value row at the scrutinee's right code (\isn{rim\_cm\_jn\_recv});
the closings extended by the scrutinee's value and the inner recursor
are then related over $Z :: \NT :: \Delta$, the premise for the step
body gives the motive's relation at its codes, and transport of $Z$
moves it to the closing whose head is the successor of the scrutinee.
On the left, the value row at the code of the successor, the
successor row and the double closure $\beta$ step
(\isn{rim\_gmk\_beta2}, one lemma for the two $\beta$ steps), joined by
transitivity, lead from the outer recursor to the body's code, and a
second saturation closes.
Formation, zero and the successor rules (\isn{rim\_s\_natF},
\isn{rim\_s\_zeroI}, \isn{rim\_s\_sucI}, \isn{rim\_s\_sucEq}) follow from
$\mathrm{KTb}$ at $\NT$ (\isn{rim\_KTb\_Nat}: transport is trivial since
$\per{\NT}$ reads no closing; symmetry and transitivity by
\isn{rim\_df\_sym}, \isn{rim\_df\_trans}) and from the successor's value
law.  No arithmetic totality and no ground induction is used; the only
induction rule is the signature's number induction.

\subsection{The other formers}
\label{sec:app-codes:other}

Each of the remaining formers has the same three parts: genericity of
the formed type from that of its components (\isn{rim\_KTb\_Sig},
\isn{rim\_KTb\_Plus}, \isn{rim\_KTb\_Id}, \isn{rim\_KTb\_Fin}), the
formation and equality rules, and the element rules by the clause and
the machine's rows, with saturation along joinability.
\begin{itemize}
\item $\Sigma$ (\isn{GMK\_FSg}): the compiled split of a scrutinee $w$
  with body $z$ at $\rho$ is joinable with $z$ compiled at the
  environment $P_1\Cc{w}{\rho} :: P_0\Cc{w}{\rho} :: \rho$, the two
  projections of the scrutinee's code pushed onto $\rho$ (\isn{rim\_gmk\_jn\_split}).  The premise for the body gives the
  motive's relation at the closing whose new entry is the compiled pair of
  the scrutinee's projections; genericity of the motive over the $\Sigma$
  context moves it to the closing whose new entry is the scrutinee, along
  the relation of that pair with the scrutinee (\isn{rim\_sig\_repair}:
  the projections of the pair are joinable with those of the scrutinee,
  and the second component is moved along the first by genericity of
  $B$; the related closings are \isn{rim\_Rel\_ZPair}); saturation along
  the split's run closes.
\item $+$ (\isn{GMK\_FPl}): the injections are tagged by the values $0$
  and $1$; the eliminator splits on the tag (\isn{rim\_plus\_cases}),
  follows the case rows of the machine (\isn{rim\_gmk\_jn\_case0},
  \isn{rim\_gmk\_jn\_case1}), moves the motive to the closing whose new
  entry is the scrutinee (\isn{rim\_Rel\_ZInl}, \isn{rim\_Rel\_ZInr}),
  and saturates.
\item Identity (\isn{GMK\_FId}): reflexivity compiles to the numeral code
  of $0$ (\isn{rim\_s\_reflI}); reflection (\isn{rim\_s\_idRefl}) reads
  the index relation off the first conjunct of the relation and composes
  it, by transitivity, with the element genericity of the index $y$,
  which $\mathrm{KT}$ of the identity type carries; uniqueness of
  identity proofs (\isn{rim\_s\_uip}) holds because the relation of an
  identity type says nothing about its elements beyond their value $0$
  (\isn{rim\_val0\_refl}).
\item The finite types (\isn{GMK\_FFin}): the relation is an existential
  value below $n$; the eliminator by the case analysis
  \isn{rim\_fin\_cases} on a value below $n$, the machine's row for the
  finite eliminator (\isn{rim\_gmk\_jn\_finrec}) and saturation.
\end{itemize}

\subsection{The two guards}
\label{sec:app-codes:guards}

\paragraph{Positivity in \rga.}  \rga's implication introduction asks
for a decided antecedent (\isn{ir\_impI\_bool}: from $\Gamma \vdash
a\,\mathsf B$ and $a, \Gamma \vdash b$, infer $\Gamma \vdash a \to b$).
The host locale \isn{gmk\_host} (\cref{thm:tk-host}) provides
that decision at the guard: \isn{adm\_dec} decides the hypothesis at an
admissible domain, at a well-formed context, for numeric arguments,
witness and environment.

\begin{lem}[The matrix is decided; classical, the conclusion a derivation in every strip calculus with \rga's rules]
\label{lem:app-codes:matB}
At a positive type, with a numeric environment and numeric $x, x', w$,
$\Gamma \vdash \mathsf{mat}_A(\tau, \rho; x, x', w)\,\mathsf B$.
\thmnames{\isn{gmk\_mat\_B}}{}
\end{lem}

\noindent
\emph{Proof.}  Induction on $A$.  At $\NT$ the matrix is a conjunction
of two equations between run expressions and value states, each
decided by \isn{ir\_eqTI} since both sides are numbers
(\isn{gmk\_matN\_B}); $\Fin{m}$ adds the decided equation of a truncated
difference with $0$; identity, $\Sigma$ and $+$ combine the components
by \isn{gmk\_andTI} and \isn{ir\_orTI}, the projections of the witness
being numbers (\isn{gmk\_cpFst\_N}, \isn{gmk\_cpSnd\_N}).  The product
case does not arise.  \qed

\noindent
So positivity is a guard of every strip calculus with \rga's rules
(\isn{gmk\_host\_pos}): positivity is stable under substitution
(\isn{gmk\_pos\_sub}) and the hypothesis at a positive domain is the
matrix.  Every host of \isn{gmk\_host} meets the generic interface at
$\mathsf{imp}_{\mathrm R}$ (\isn{rim\_host\_R}): introduction decides the
hypothesis at the filtered context of well-formed hypotheses and weakens
back (\isn{gmk\_adm\_decS}, with the strip rule), then applies
\isn{ir\_impI\_bool}, the only implication introduction of the reading;
elimination is modus ponens (\isn{ir\_mp}).  \rga's own entailment is
such a host (the sublocale \isn{gmkR} of \isn{rga}, from
\isn{gmk\_host\_pos} at \rga's strip calculus), and \isn{gmk\_soundP}
(\cref{thm:tk-soundP}) is \isn{gmk\_soundG}, the re-export of
\cref{lem:app-codes:soundG}, at the source guard \isn{gml\_pos}, which
erases to \isn{gmk\_pos} (\isn{gmk\_pos\_er}).  At a domain of the form
$\NT \to \NT$ the hypothesis would be the relation of a product, a
universal over an implication with existentials inside, and the
decision of \cref{lem:app-codes:matB} does not apply to it; the guard
excludes such domains.  That the guard is needed for a sound reading is
not claimed (the prediction of \cref{sec:pgfront:argued}).

\paragraph{Arithmetic totality.}  A host with arithmetic totality
(\isn{gma\_host}, \cref{thm:tk-gmahost}) is a strip calculus with the
rule \isn{ir\_allTI}: from $\Gamma \vdash \forall v.\,(u\,v)\,\mathsf B$
infer $\Gamma \vdash (\forall u)\,\mathsf B$.  Its open form
\isn{ir\_allTI\_open} concludes $\Gamma \vdash (\forall\lambda
c)\,\mathsf B$ from $v_0\,\mathsf N, \uparrow\Gamma \vdash c\,\mathsf B$,
and so decides universals and existentials at a fresh variable
(\isn{gma\_allqTI}, \isn{gma\_exqTI}).

\begin{lem}[Every relation instance is decided; classical, the conclusion a host derivation]
\label{lem:app-codes:perB}
In a host with arithmetic totality, for every erased type $X$, every
closing whose environment is numeric at $\Gamma$, and numeric $z, z'$,
$\Gamma \vdash \per{X}(\tau, \rho; z, z')\,\mathsf B$, where
$\mathsf{per}$ is the relation \isn{gmk\_per} of \cref{sec:tcodes:per}.
\isastmt{gma-per-B}
\thmnames{\isn{gma\_per\_B}}{}
\end{lem}

\noindent
\emph{Proof.}  Induction on $X$, with the motive: for every $\Gamma$,
$\tau$, $\rho$, $z$, $z'$, if $\rho$ is numeric at $\Gamma$ and $z, z'$
are numbers there, the instance is decided at $\Gamma$.  The motive
generalizes over the context, because the product case calls the
hypothesis at $\Gamma_3$.
\begin{itemize}
\item \emph{The value atom} (\isn{gma\_cmVal\_B}).  $\Val(c, n)$ is an
  existential over a step count of an equation between two numbers
  (\isn{gmk\_cmVal\_exq}); the equation is decided at the open step
  count by \isn{ir\_eqTI}, and \isn{gma\_exqTI} decides the existential.
  This step uses arithmetic totality.
\item $\NT$, $\Fin{m}$: existentials over a value of conjunctions of
  value atoms (and, at $\Fin{m}$, a decided equation), decided by
  \isn{gma\_exqTI} and \isn{gmk\_andTI}.
\item Identity: the hypothesis at the index codes (numbers by
  \isn{gmk\_C\_N}) and two value atoms.
\item $\Sigma$, $+$: conjunction and disjunction of decided instances, the
  environment of $\Sigma$'s second component extended by the number
  $P_0z$.
\item $\Pi$, worked in full.  At $\Gamma_3$, the environment $\rho_3$ is
  numeric and $v_2, v_1, v_0$ are numbers.
  \begin{enumerate}
  \item The hypothesis $\mathsf{hyp}_A(\tau, \rho_3; v_2, v_1, v_0)$ is
    decided: at a positive $A$ it is the matrix,
    \cref{lem:app-codes:matB}; otherwise it is $\per{A}(\tau, \rho_3;
    v_2, v_1)$, decided by the hypothesis of the induction at $A$.
  \item The codomain instance $\per{B}(\tau^{+}, v_2 :: \rho_3;
    \cmapp{z_3}{v_2}, \cmapp{z'_3}{v_1})$ is decided by the hypothesis at
    $B$, the environment $v_2 :: \rho_3$ numeric and the applied codes
    numbers (\isn{gmk\_N\_app}).
  \item An implication between decided formulas is decided
    (\isn{gma\_impTI}: $a \to b$ is $\neg a \lor b$).
  \item Three applications of \isn{gma\_allqTI}, one per binder, decide
    the clause at $\Gamma$.
  \end{enumerate}
\item $\UT$, $\TdT{a}$: $0 = \Sx\,0$, decided by \isn{ir\_eqTI}.  \qed
\end{itemize}

\noindent
That an instance is derivably decided does not mean that it is derivable:
the instance of \cref{thm:tk-ex}(3) is decided
by the lemma and derived by no omega-sound host with arithmetic totality
(\isn{gpg\_ctl\_refute\_PiF}).  The decision enters the reading only at
one place.
\isn{gma\_host\_top} proves the host locale \isn{gmk\_host} at the trivial guard:
substitution stability is trivial, and \isn{adm\_dec} is
\cref{lem:app-codes:matB} at a positive domain and
\cref{lem:app-codes:perB} at every other domain.
\isastmt{gma-host-top}
\noindent
So every host with arithmetic totality is a host of \isn{gmk\_host} at
$\lambda\_.\,\mathrm{True}$ (the sublocale \isn{gmkA}), and so of
\isn{rim\_host} at $\mathsf{imp}_{\mathrm R}$ (\isn{rim\_host\_ati}).
\isn{gma\_soundT} (\cref{thm:tk-soundT}) is \isn{gmk\_soundG} at the
trivial source guard, after \isn{gml\_derGF\_True}.  The same host also
meets the unguarded interface (\isn{rim\_host\_top\_ati}; its
introduction is \isn{rim\_host\_ati}'s at the trivial guard), and
\isn{gma\_soundT\_top}, proved from \cref{lem:app-codes:soundT} and the
folding equation \isn{gmk\_holds\_rimeq}, is the same proposition as
\isn{gma\_soundT}; an ML block of \isn{GMA\_Host} compares the two
propositions up to renaming of bound variables and fails the build if they
differ.  The test theories cited below compute the dependency cone of a
theorem (the common vocabulary, Appendix~\ref{sec:app-proofs}) at build time
and fail the build when a listed fact required in it is missing or a listed
excluded fact is present; a claim that a fact is absent is a claim about the
facts on the test's list.  \isn{GMA\_Check} checks that the cone of
\isn{gma\_soundT} contains \isn{ir\_allTI} (from \isn{gma\_per\_B} on) and
none of its listed omega-soundness facts (\isn{omega\_sound},
\isn{omega\_sound0}, \isn{rga\_omega\_sound}), nor \rga's consistency,
witness, closed-value and soundness theorems or the omega assumption
\isn{gma\_om}.

\subsection{Numeral values and consistency at codes}
\label{sec:app-codes:val}

This part is transcribed in full.  Its results are classical statements
whose value facts are host derivations; the numeral is a HOL object,
extracted from the derivations by a HOL theorem about the host.  The
value is the machine value of the compiled code; no reduction of source
expressions is involved.

\paragraph{Closed readings.}  At the empty erased context, the identity
closing with the empty environment is related to itself at every
$\Theta$ (\isn{gmk\_Rel\_closed}), and the compiled code of every closed
object is a number (\isn{gmkC\_N}).  So a closed element judgment
$\snull \vdash c : A$ of $\Mpos$ gives the one \rga derivation $\snull
\vdash \per{\er{A}}(\Ccl{c}, \Ccl{c})$ (\isn{gmk\_closed\_El}: the
per-form corollary of \cref{thm:tk-soundP} at the empty context, then
\isn{gmk\_sE\_D}, the re-export of \isn{rim\_sE\_D}, at the identity
closing, by \isn{gmk\_Rel\_closed}).  At $\NT$ this is
$\per{\NT}(\Ccl{c}, \Ccl{c})$, the existential $\exists
v.\,\Val(\Ccl{c}, v) \land \Val(\Ccl{c}, v)$ (\isn{gmk\_total\_N}).  For a
closed $f : \NT \to \NT$ and a number $m$, the relation at $\NT$ relates
the numeral code $\widehat{\num m}$ to itself (\isn{gmk\_N\_val}), and
elimination (\cref{lem:app-codes:piE}(2)) at the closed reading of $f$
gives $\per{\NT}(\cmapp{\Ccl{f}}{\widehat{\num m}},
\cmapp{\Ccl{f}}{\widehat{\num m}})$ (\isn{gmk\_total\_fun}).  The test
theory \isn{GMK\_CheckS} checks that the cones of these three results contain
none of its twenty-four listed facts, among them \rga's witness, consistency
and soundness theorems, omega-soundness and \ati.

\paragraph{The quantified totality sentence.}  The statement
(\cref{thm:tk-totall}) is:
\isastmt{gmk-total-fun-all}
For a closed $f : \NT \to \NT$ of $\Mpos$, let $F \ldef \Ccl{f}$ and let
$\Theta \ldef \{v_0\,\mathsf N\}$, the context whose one hypothesis says that
the variable $v_0$ is a number.  \isn{gmk\_total\_fun\_all} concludes
$\snull \vdash_{\rga} \mathbf A \cdot \lambda\, \per{\NT}(\cmapp{F}{\hat
v_0}, \cmapp{F}{\hat v_0})$ in three steps.
\begin{enumerate}
\item \emph{The closed reading, weakened.}  \isn{gmk\_closed\_El} gives
  $\snull \vdash_{\rga} \per{\NT \to \NT}(F, F)$, and weakening
  (\isn{ir\_weaken0}) gives the same at $\Theta$.
\item \emph{Elimination at the variable.}  At $\Theta$, $v_0$ is a number
  (\isn{ir\_hyp}), so is its numeral code $\hat v_0$ (\isn{cm\_codes\_N}),
  and the relation at $\NT$ relates $\hat v_0$ to itself (\isn{gmk\_N\_val}).
  The compiled code $F$ is a number (\isn{gmkC\_N}).  The product
  elimination of the reading (\cref{lem:app-codes:piE}(2), here
  \isn{gmkR.gmk\_pi\_E}) gives $\Theta \vdash_{\rga}
  \per{\NT}(\cmapp{F}{\hat v_0}, \cmapp{F}{\hat v_0})$.
\item \emph{The universal.}  \rga's universal introduction at an open
  context (\isn{ir\_allI\_open}) turns the derivation at $\Theta$ into the
  universal at $\snull$.\qed
\end{enumerate}
Unlike \isn{gmk\_total\_fun}, which instantiates at the numeral code of each
closed numeral $\num m$ separately, the elimination here is at an open
number, so the universal is introduced inside \rga.  The steps beyond the
closed reading are rules of \rga\ and of the reading.  The test theory
\isn{GRK\_TotCheck} checks at build time that the cone contains
\isn{gmk\_closed\_El} and \isn{ir\_allI\_open} and none of \rga's
soundness, omega-soundness, consistency, witness and disjunction
theorems (among them \isn{rga\_sound}, \isn{rga\_omega\_sound},
\isn{rga\_consistent}, \isn{rga\_not\_all\_witness}), none of the
corresponding facts of the host of \cref{sec:rimp}, and neither
\isn{gmk\_consistent} nor \isn{grk\_consistent\_calc}; live controls
confirm that its tests fire.

\paragraph{The \rga facts used.}
\begin{itemize}
\item \emph{Witness} (\isn{rga\_not\_all\_witness}): if $\snull
  \vdash_{\rga} \neg\forall u$, then $\snull \vdash_{\rga}
  \neg(u\,\num n)$ for some $n$.  Its proof passes through \rga's
  soundness and completeness at closed sentences for its evaluation
  semantics (\isn{rga\_open\_iff}): the refuted universal evaluates to
  false, and the evaluation of a false universal carries a derivation of
  a refuted numeral instance (\isn{osr\_A\_app\_False\_inv}).
\item \emph{Functionality of values} (\isn{cm\_val\_fun}): if $c, v, w$
  are numbers, $\Val(c, v)$ and $\Val(c, w)$, then $v = w$; an \rga
  derivation at open codes.
\item \emph{Consistency} (\isn{rga\_consistent}): \rga does not derive
  both $c$ and $\neg c$ at the empty context, proved from \rga's
  soundness for its evaluation semantics (\isn{rga\_sound}).
\end{itemize}

\begin{lem}[A relation instance at $\NT$ gives a common numeral value; classical]
\label{lem:app-codes:canon}
If $\snull \vdash_{\rga} \per{\NT}(c, d)$, there is an $n$ with $\snull
\vdash_{\rga} \Val(c, \num n)$ and $\snull \vdash_{\rga} \Val(d, \num
n)$.
\thmnames{\isn{gmk\_codeval\_N2}}{}
\end{lem}

\noindent
Its one-code form, at $d = c$, is \isn{df\_canon\_N} of the data
fragment (theory \isn{DF\_Frag}), proved the same way.

\noindent
\emph{Proof.}
\begin{enumerate}
\item The existential is $\neg\forall\lambda\neg b$ with $b =
  \Val(c_1, v_0) \land \Val(d_1, v_0)$, the codes lifted by one.
\item The witness fact gives $n$ with $\snull \vdash \neg((\lambda\neg
  b)\,\num n)$.
\item A head step backwards through the refutation (\isn{ir\_conv\_negE}
  at \isn{hs\_beta}) gives $\snull \vdash \neg\neg[\num n/v_0]b$, and
  double-negation elimination gives $[\num n/v_0]b = \Val(c, \num n) \land
  \Val(d, \num n)$.
\item Conjunction elimination.  \qed
\end{enumerate}

\begin{lem}[Numeral values derived in \rga\ are unique; classical]
\label{lem:app-codes:unique}
If $\snull \vdash_{\rga} c\,\mathsf N$, $\snull \vdash_{\rga} \Val(c, \num
a)$ and $\snull \vdash_{\rga} \Val(c, \num b)$, then $a = b$.
\thmnames{\isn{df\_canon\_N\_unique}}{}
\end{lem}

\noindent
\emph{Proof.}  Suppose $a \neq b$.  Functionality gives $\snull \vdash
\num a = \num b$; \rga derives the refutation $\neg(\num a = \num b)$ of
distinct numerals (\isn{ir\_num\_ne}); consistency is contradicted.
\qed

\begin{thm}[The numeral value of the compiled code; classical]
\label{lem:app-codes:gmkval}
For a closed element $c : \NT$ of $\Mpos$ there is exactly one $n$ with
$\snull \vdash_{\rga} \Val(\Ccl{c}, \num n)$; for a closed $f : \NT \to
\NT$ of $\Mpos$ and every $m$, exactly one $n$ with $\snull
\vdash_{\rga} \Val(\cmapp{\Ccl{f}}{\widehat{\num m}}, \num n)$.
\isastmt{gmk-codeval-N}
\isastmt{gmk-codeval-fun}
\thmnames{\isn{gmk\_codeval\_N}, \isn{gmk\_codeval\_fun}}{}
\end{thm}

\noindent
\emph{Proof.}  For $c : \NT$: the one-code form of
\cref{lem:app-codes:canon} (\isn{df\_canon\_N}) at \isn{gmk\_total\_N}
gives $n$ with $\snull \vdash_{\rga} \Val(\Ccl{c},
\num n)$; any $n'$ with the same property equals $n$ by
\cref{lem:app-codes:unique}, the code being a number.  For $f$: the same
at \isn{gmk\_total\_fun}, the applied code a number by
\isn{cm\_codes\_N}.  \qed

\noindent
This is \cref{thm:tk-codeval}.  The test theory \isn{GMK\_CheckS} pins the
listed facts in its cone: exactly the witness fact and consistency, \rga's
soundness \isn{rga\_sound}, the soundness and completeness facts
\isn{rga\_open\_iff} and \isn{rga\_complete\_open}, and \isn{df\_canon\_N},
\isn{df\_canon\_N\_unique}.

\paragraph{Two refutations in every host.}  Both hold in every host of
\isn{rim\_host}, at every former.

\begin{lem}[Elimination at $\Fin{0}$ and at $0$ and its successor; classical, the conclusions host derivations]
\label{lem:app-codes:refute}
\begin{enumerate}
\item If $\Theta \vdash \per{\Fin{0}}(\tau, \rho; z, z')$ with $z, z'$
  numbers, then $\Theta \vdash c$ for every $W$-well-formed $c$.
\item If $\Theta \vdash \per{\NT}(\widehat{\mathbf 0},
  \cmapp{\mathrm{succ}}{\widehat{\mathbf 0}})$, then $\Theta \vdash c$
  for every $W$-well-formed $c$.
\end{enumerate}
\thmnames{\isn{rim\_fin0\_E}, \isn{rim\_N01\_E}}{}
\end{lem}

\noindent
\emph{Proof.}  (1)  The relation is the existential $\exists
v.\,(\Val(z, v) \land \Val(z', v)) \land \dot{(\Sx\,v)} = 0$, with $\dot{(\Sx
v)}$ the truncated difference of $\Sx\,v$ and $0$.  Eliminate it at the
witness $v_0$.  The bound conjunct $\Sx\,v_0 \mathbin{\dot-} 0 = 0$ gives,
by \isn{rim\_fin\_cases} at $n = 0$, the equation $\Sx\,v_0 = 0$ (the
truncated difference at $0$ is its first argument), which \isn{ir\_suc\_ne0}
refutes; \isn{ir\_negE} concludes $c$.

(2)  Eliminate the existential at the witness $v_0$.  The machine
computes $\Val(\widehat{\mathbf 0}, \mathbf 0)$ and
$\Val(\cmapp{\mathrm{succ}}{\widehat{\mathbf 0}}, \Sx\,\mathbf 0)$
(\isn{rim\_cm\_val\_num}, \isn{rim\_cm\_val\_suc}).  Functionality at
the witness gives $v_0 = \mathbf 0$ and $v_0 = \Sx\,\mathbf 0$, hence
$\Sx\,\mathbf 0 = \mathbf 0$, refuted by \isn{ir\_suc\_ne0}.  \qed

\begin{thm}[Consistency of the sub-calculus; classical]
\label{lem:app-codes:gmkcon}
$\Mpos$ derives no closed element of $\Fin{0}$, and does not derive $0 =
\Sx\,0 : \NT$ at the empty context.
\isastmt{gmk-consistent}
\thmnames{\isn{gmk\_consistent}}{}
\end{thm}

\noindent
\emph{Proof.}  A closed element $c : \Fin{0}$ gives $\snull \vdash_{\rga}
\per{\Fin{0}}(\Ccl{c}, \Ccl{c})$ by \isn{gmk\_closed\_El}, and
\cref{lem:app-codes:refute}(1) gives $\snull \vdash_{\rga} \Sx\,\mathbf 0
= \mathbf 0$.  A derivation of $0 = \Sx\,0 : \NT$ gives $\snull
\vdash_{\rga} \per{\NT}(\widehat{\mathbf 0},
\cmapp{\mathrm{succ}}{\widehat{\mathbf 0}})$ by \isn{gmk\_closed\_ElEq}
and the compilation of zero and successor (\isn{gmkC\_zero},
\isn{gmkC\_suc}), and \cref{lem:app-codes:refute}(2) gives the same
equation.  \rga refutes it (\isn{ir\_suc\_ne0}), and \isn{rga\_consistent}
excludes both (\isn{gmk\_bot}).  \qed

\noindent
This is \cref{thm:tk-con}, proved in HOL from \rga's consistency, which is
itself proved from \rga's soundness for its evaluation semantics.

\paragraph{The route in an omega-sound host with arithmetic totality.}
\oga has no witness property (\cref{thm:tk-nowit},
\isn{oga\_no\_witness\_property}), so the numeral is found from truth in
\rga's omega model $\Mw$ (\isn{omv}).  The locale \isn{gma\_omhost} adds
one assumption to \isn{gma\_host} (\cref{thm:tk-om}): every sentence the
host derives at the empty context is true in $\Mw$ (\isn{gma\_om}).  The
closed readings and totality in such a host, \isn{gma\_closed\_El},
\isn{gma\_total\_N} and \isn{gma\_total\_fun}, are proved exactly as
their \rga twins above, from \isn{gma\_soundT} in place of
\isn{gmk\_soundP}, and use no omega assumption.  Five HOL facts about
\rga connect truth with \rga derivations (\isn{GMA\_Omega}, context
\isn{rga}).
\begin{itemize}
\item \isn{gma\_omv\_exq}: a true existential has a true numeral
  instance (\isn{omv\_not\_all\_witness}, then inversion at the
  application of a $\lambda$ and at negation).
\item \isn{gma\_omv\_and}: both conjuncts of a true conjunction are true.
\item \isn{gma\_true\_eq}: if $\snull \vdash_{\rga} L\,\mathsf N$,
  $\snull \vdash_{\rga} R\,\mathsf N$ and $L = R$ is true, then $\snull
  \vdash_{\rga} L = R$.  Proof: \rga's closed-value theorem
  (\isn{closed\_val}, resting on \rga's soundness and completeness at
  closed values for its evaluation semantics) gives $p, q$ with $\snull
  \vdash L = \num p$ and $\snull \vdash R = \num q$; \rga's
  omega-soundness (\isn{rga\_omega\_sound}) makes both equations true;
  inversion of truth at equations and numerals and uniqueness of truth
  values (\isn{omv\_eq\_inv}, \isn{omv\_num\_inv}, \isn{omv\_unique})
  give $p = q$; transitivity and symmetry finish.
\item \isn{gma\_true\_cmVal}: if $\snull \vdash_{\rga} c\,\mathsf N$ and
  $\Val(c, \num n)$ is true, then $\snull \vdash_{\rga} \Val(c, \num n)$.
  Proof: $\Val$ is an existential over a step count $k$ of an equation
  between the run of $c$ for $k$ steps and the value state of $\num n$;
  \isn{gma\_omv\_exq} gives a true instance at a numeral $\num k$;
  \isn{gma\_true\_eq} derives it (both sides numbers by
  \isn{gmk\_run\_N}, \isn{gmk\_vst\_N}); existential introduction at
  $\num k$ (\isn{gmk\_exqI}).
\item \isn{gma\_true\_dperN}: if $c, d$ are closed numbers for \rga and
  $\per{\NT}(c, d)$ is true, some $n$ has $\snull \vdash_{\rga} \Val(c,
  \num n)$ and $\snull \vdash_{\rga} \Val(d, \num n)$.  Proof:
  \isn{gma\_omv\_exq} and \isn{gma\_omv\_and} (\isn{gma\_omv\_dperN}),
  then \isn{gma\_true\_cmVal} twice.
\end{itemize}

\begin{lem}[Numerals and numeral values in an omega-sound host; classical]
\label{lem:app-codes:gmaunique}
In an omega-sound host with arithmetic totality: if $\snull \vdash \num
a = \num b$, then $a = b$; and two numeral values of one number code
that the host derives at the empty context are equal.
\isastmt{gma-val-unique}
\thmnames{\isn{gma\_om\_num}, \isn{gma\_val\_unique}}{}
\end{lem}

\noindent
\emph{Proof.}  The equation is true by \isn{gma\_om}; inversion at the
equation and at the numerals gives $a = b$.  For values, functionality
of values in the host (\isn{gmk\_cm\_val\_fun}, the transferred
\isn{cm\_val\_fun}) gives $\snull \vdash \num a = \num b$.  \qed

\begin{thm}[Unique numeral values; classical]
\label{lem:app-codes:gmaval}
In an omega-sound host with arithmetic totality, for a closed element $c
: \NT$ of $\Mc$ there is exactly one $n$ such that the host derives
$\Val(\Ccl{c}, \num n)$ at the empty context.
\isastmt{gma-codeval-N}
\thmnames{\isn{gma\_codeval\_N}}{}
\end{thm}

\noindent
\emph{Proof.}
\begin{enumerate}
\item \isn{gma\_total\_N} gives $\snull \vdash \per{\NT}(\Ccl{c},
  \Ccl{c})$ in the host.
\item \isn{gma\_om} makes this sentence true in $\Mw$.
\item \rga derives that $\Ccl{c}$ is a number (\isn{gmkC\_N}), so
  \isn{gma\_true\_dperN} gives $n$ with $\snull \vdash_{\rga}
  \Val(\Ccl{c}, \num n)$, and \isn{rga\_embed} carries it into the host
  (\isn{gma\_dperN\_val}).
\item Uniqueness is \cref{lem:app-codes:gmaunique}.  \qed
\end{enumerate}

\noindent
\isn{gma\_codeval\_fun} is the same proof at \isn{gma\_total\_fun}, the
applied code a number for \rga by \isn{cm\_codes\_N}.  Together with
\cref{lem:app-codes:gmaunique} these are \cref{thm:tk-codevalT}.  No
witness theorem enters: \isn{GMA\_Check} checks that \rga's witness theorem,
consistency and soundness are absent from the cone, and pins the listed facts
present in it: \ati, the host's omega-soundness \isn{gma\_om}, \rga's
omega-soundness, and \rga's closed-value theorem with the two facts it is
proved from.

\begin{thm}[Consistency of the universe-free calculus; classical]
\label{lem:app-codes:gmacon}
If an omega-sound host with arithmetic totality exists, $\Mc$ derives no
closed element of $\Fin{0}$ and does not derive $0 = \Sx\,0 : \NT$ (the
statement is inside the locale \isn{gma\_omhost}).
\isastmt{gma-consistent}
\thmnames{\isn{gma\_consistent}}{}
\end{thm}

\noindent
\emph{Proof.}  As for \cref{lem:app-codes:gmkcon}, from
\isn{gma\_closed\_El} and \isn{gma\_closed\_ElEq}, with the two
refutations of \cref{lem:app-codes:refute} in the host (the sublocale
\isn{gmkA} re-exports them as \isn{gmk\_fin0\_E} and \isn{gmk\_N01\_E}).
Both give $\snull \vdash \Sx\,\mathbf 0 = \mathbf 0$ in the host.  That
equation is $\num 1 = \num 0$, and \isn{gma\_om\_num} turns it into $1 =
0$ (\isn{gma\_bot}).  \qed

\noindent
So the consistency of \cref{thm:tk-conT} rests on the host's
omega-soundness, not on its consistency.  At \oga the assumption is the
HOL theorem \isn{omega\_sound0} (the sublocale \isn{gOm} of \isn{oga}).

\paragraph{The value as a derivation in \rga.}

\begin{thm}[Unique numeral values of the compiled code, derived in \rga; classical, each value statement an \rga derivation]
\label{lem:app-codes:gpgval}
In an omega-sound host with arithmetic totality, for a closed element $c
: \NT$ of $\Mc$ there is exactly one $n$ such that \rga derives
$\Val(\Ccl{c}, \num n)$ at the empty context.
\isastmt{gpg-codeval-N-rga}
\thmnames{\isn{gpg\_codeval\_N\_rga}}{}
\end{thm}

\noindent
\emph{Proof.}
\begin{enumerate}
\item Existence: steps~1 to~3 of the proof of \cref{lem:app-codes:gmaval},
  stopped before the embedding: \isn{gma\_total\_N}, \isn{gma\_om},
  \isn{gma\_true\_dperN}.
\item Uniqueness in \rga (\isn{gpg\_val\_unique\_rga}): functionality
  of values gives $\snull \vdash_{\rga} \num a = \num b$, and \rga's
  omega-soundness (\isn{gpg\_num\_eq\_rga}: the equation is true, and
  inversion gives $a = b$) concludes.  \qed
\end{enumerate}

\noindent
\isn{gpg\_codeval\_fun\_rga} is the same at \isn{gma\_total\_fun}, and
\isn{gpg\_codeval\_N\_oga} is the instance at \oga.  This is
\cref{thm:tk-codeval-rga}.  The conclusion is about \rga, while the
warrant passes through the host's reading, which uses arithmetic
totality, the host's omega-soundness, and two facts about \rga: its
omega-soundness (\isn{rga\_omega\_sound}, for uniqueness and inside
\isn{gma\_true\_eq}) and its closed-value theorem (\isn{closed\_val},
inside \isn{gma\_true\_dperN}); the test theory \isn{GPG\_Check} pins the
listed facts in the cone to exactly these, with \ati, the omega assumption
and the two facts under \isn{closed\_val}, and checks that \rga's
consistency, soundness and witness theorems are absent.

\subsection{The frontier}
\label{sec:app-codes:front}

This part is transcribed in full.

\paragraph{Curry's argument.}  The locale \isn{gpg\_rimp\_core} fixes, in
a calculus with \rga's rules (\isn{gcalc}), a binary former $\rimp$ that
is well formed exactly when its arguments are, commutes with the
substitution at the outermost bound variable, and satisfies modus
ponens; \isn{gpg\_rimp} adds introduction from $a, \Gamma \vdash b$, for
well-formed $a$, with no further premise.
\isastmt{gpg-rimp-core-axioms-def}
\isastmt{gpg-rimp-axioms-def}

\begin{thm}[Curry; classical]
\label{lem:app-codes:curry}
In every instance of \isn{gpg\_rimp}, $\snull \vdash 0 = 1$.
\isastmt{gpg-curry}
\thmnames{\isn{gpg\_curry}}{}
\end{thm}

\noindent
With \cref{lem:app-codes:rimpcore}, this is \cref{thm:pf-curry}.
\emph{Proof.}  Let $\varphi = \mathrm{Fix}(\lambda(v_0 \rimp
\uparrow(0 = 1)))$ (\isn{gpg\_cfix}), built with \rga's fixed-point
combinator \isn{trmFix}.  It is well formed, and two head steps lead from
$\varphi$ to $\varphi \rimp (0 = 1)$: the fixed-point step
(\isn{gpg\_cstep1}, by \isn{fix\_step}) to $(\lambda(v_0 \rimp
\uparrow(0 = 1)))\cdot\varphi$, and a $\beta$-step with the substitution
law (\isn{gpg\_cstep2}).  The derivation has six steps.
\begin{enumerate}
\item $\varphi \vdash \varphi$ (\isn{ir\_hyp}).
\item $\varphi \vdash \varphi \rimp (0 = 1)$, by \isn{ir\_convE} twice
  along the two head steps.
\item $\varphi \vdash 0 = 1$, by modus ponens from steps~2 and~1.
\item $\snull \vdash \varphi \rimp (0 = 1)$, by the introduction rule.
\item $\snull \vdash \varphi$, by \isn{ir\_conv} twice, backwards along
  the two head steps.
\item $\snull \vdash 0 = 1$, by modus ponens from steps~4 and~5.  \qed
\end{enumerate}

\noindent
The proof uses the hypothesis rule, the two conversion rules and the
two rules of $\rimp$; the test theory \isn{GPG\_Check} checks that its
cone holds none of the listed consistency, soundness, omega-soundness,
totality and model facts.

\begin{lem}[\rga's implication meets the core assumptions, and no former over \rga\ meets the full ones; classical]
\label{lem:app-codes:rimpcore}
In every calculus with \rga's rules, \rga's implication $a \to b = \neg a
\lor b$ meets \isn{gpg\_rimp\_core}.  No former meets \isn{gpg\_rimp} at
\rga's entailment.
\isastmt{gpg-rimp-core-imp}
\thmnames{\isn{gpg\_rimp\_core\_imp}, \isn{gpg\_rimp\_not\_rga}}{}
\end{lem}

\noindent
\emph{Proof.}  Well-formedness and the substitution law hold by the
definitions of $\to$, $\lor$, $\neg$; modus ponens is \isn{ir\_mp}, with
the consequent's well-formedness from that of the implication
(\isn{g\_wff}).  For the second claim, \cref{lem:app-codes:curry} at
\rga would give $\snull \vdash 0 = 1$, and \rga refutes $0 = 1$
(\isn{rs\_ne01}); \isn{rga\_consistent} excludes both.  \qed

\noindent
\rga's implication escapes the argument because its introduction rule
\isn{ir\_impI\_bool} asks for $\Gamma \vdash \varphi\,\mathsf B$, and at
the fixed point that premise is exactly what fails: step~4 is not
available.

\paragraph{The control at a non-positive domain.}

\begin{lem}[No element at a product over a non-positive domain; classical]
\label{lem:app-codes:ctl}
$\Mpos$ derives no closed element of $(\NT \to \NT) \to \NT$.
\isastmt{gpg-ctl-no-el-nonpos}
\thmnames{\isn{gpg\_ctl\_no\_el\_nonpos}}{}
\end{lem}

\noindent
\emph{Proof.}  Suppose $\Mpos$ derives $f : (\NT \to \NT) \to \NT$ at
the empty context.  \cref{thm:tk-soundP} at the empty (valid) context
gives the element judgment of the reading in \rga, so in particular
$\er{(\NT \to \NT) \to \NT}$ is a type over the empty erased context
(\isn{gmk\_sE\_T}), so $\mathrm{KT}$ holds there (\isn{gmk\_sT\_KT}).
$\mathrm{KT}$ of a product requires the guard at its domain:
$\mathit{adm}(\NT \to \NT)$, here $\isn{gmk\_pos}(\PiT{\NT}{\NT})$, which
is false.  \qed

\noindent
The proof uses no consistency or truth fact: the reading's genericity
carries the guard, and the guard is a HOL predicate.
\isn{gpg\_ctl\_no\_el\_nonpos\_cod} is the same argument at the type
judgment of $\SigT{\NT}{((\NT \to \NT) \to \NT)}$, through the
$\Sigma$ clause of $\mathrm{KT}$.

\paragraph{Adoption: the semantics and the interface.}  The certificate
semantics is the witnessed evaluation of the locale \isn{gsem}, at a step
relation $S$ that extends \rga's: a value evaluation (\isn{gwosr}) and a
head evaluation (\isn{gwhev}) with step indices, whose clause for a true
universal, \isn{gwosr\_allT}, asks for a certificate, an $S$-derivation
of $(\uparrow u)\cdot v_0$ from $v_0\,\mathsf N$ whose code is below the
step index, and for true numeral instances.  A system is an instance
of the rule-by-rule form \isn{gsem\_sound}, the soundness half of
proof-groundedness (\cref{sec:base:cat}), when its
steps split into \rga's steps and extra steps $X$ (\isn{S\_split}), and
every extra step is sound, that is, takes premises valid for the
witnessed semantics under every well-formed substitution
(\isn{gowsjt}) to a conclusion valid in the same sense
(\isn{X\_sound}).  The soundness of every derivation (\isn{prf\_gowsjt}),
the disjunction property (\isn{gs\_disj\_prop}), the witness property for
refuted universals (\isn{gs\_not\_all\_witness}) and the absence of
fictions in the sense of \cref{sec:pgfront} (\isn{pg\_no\_fict}) are generic theorems of the locale.  The
locale and the soundness theorem are mechanized in theory
\isn{RGA\_GSem} of session \isn{RGA}, the disjunction and witness
properties in session \isn{IGA\_PGSem}, and the absence of fictions in
\isn{PG\_Sets}.  No paper transcribes the generic soundness proof.  The
IGA paper~\cite{iga-paper} states its instance at \iga, the theorem
\isn{rga.gi\_gwosr\_open\_iff}, \isn{gi\_disj\_prop} of its section
``Ground Induction'', subsection ``Soundness and consistency'', and
transcribes only the case of ground induction; the sets
paper~\cite{gset-paper} proves the absence of fictions in its appendix
``Sets and Types without ATI'', subsection ``No fictions''.  The
certificate-grounded evaluation is described in the coinduction
paper's appendix ``INGA's certificate-grounded semantics'', paragraph
``RGA's certificate-grounded evaluation''~\cite{coind-paper}.  What is
specific here is the single extra step.

\paragraph{The adoption system \rgaP.}  The warrant at an index tree $F$
and a closed, well-formed $u$ is the closed sentence
\[
  \mathrm{adrW}(F, u) \;\ldef\; \forall v.\;
  \mathrm{Chk}\bigl(\mathrm{cmp}(F)\cdot v\cdot v,\;
  \mathrm{Inst}_u(v)\bigr)
\]
(\isn{adrW}): at every $v$, the code that $F$ computes is accepted by
\rga's checker as a proof of the code $\mathrm{Inst}_u(v)$ of $u\,v$
(\isn{adrInst}).  The adoption step (\isn{adr\_step}) concludes $\forall
u$ at a context $H$ when the proof list contains $H \vdash
\mathrm{adrW}(F, u)$, and \isn{adr\_derives} is \rga's step or the
adoption step.  The warrant and its construction are those of the
Gödel paper's section ``Adoption: the reflection rule, and the
consistency family''~\cite{goedel-paper}; its appendix ``Adoption in
detail'' transcribes them.

\begin{thm}[\rgaP satisfies the rule-by-rule form of soundness; classical]
\label{lem:app-codes:adr}
\rgaP is an instance of \isn{gsem\_sound} at its step relation
\isn{adr\_derives}, the adoption step being the extra step.
\isastmt{pgf-adr-gsem-sound}
\thmnames{\isn{pgf\_adr\_gsem\_sound}}{}
\end{thm}

\noindent
This is the half of \cref{thm:pf-adopt} for \rgaP.
\emph{Proof.}  The step relation is a \isn{gstep} (\isn{pgf\_adr\_gstep}:
it contains \rga's step, is monotone in the proof list, and concludes
only well-formed formulas, the adoption step because $u$ is well
formed), so \isn{gsem} applies.  \isn{S\_split} holds by the definition
of \isn{adr\_derives}.  \isn{X\_sound} is the step case
\isn{pgf\_adr\_step\_gowsjt}, proved without an induction.  Let the
adoption step conclude $H \vdash \forall u$ from the entry $H \vdash
\mathrm{adrW}(F, u)$ of the list, let the premise be valid
(\isn{gowsjt}, the assumption \isn{JT} at that entry), and let $\sigma$
be a well-formed substitution satisfying $H$.
\begin{enumerate}
\item \emph{The warrant is witnessed-true.}  Validity at $\sigma$ gives
  an index $s$ with $\mathrm{adrW}(F, u)$ true at $s$; the warrant is
  closed (\isn{pgf\_adrW\_closed}), so $\sigma$ does not change it.
\item \emph{The certificate} (\isn{pgf\_adr\_cert}).  Inversion of the
  true universal (\isn{gwosr\_Aapp\_inv}; the false branch is
  impossible) gives an \rgaP derivation of the warrant's matrix at
  $v_0$ from $v_0\,\mathsf N$.  Universal introduction (\isn{ir\_allI})
  gives $\snull \vdash_{\rgaP} \mathrm{adrW}(F, u)$; the adoption rule
  (\isn{adr\_adopt}) gives $\snull \vdash_{\rgaP} \forall u$; weakening to
  $\{v_0\,\mathsf N\}$ and universal elimination at $v_0$
  (\isn{ir\_allE}) give $u\,v_0$, which is $(\uparrow u)\cdot v_0$
  since $u$ is closed.  This is a derivation $P'$ of \rgaP itself.
\item \emph{The instances} (\isn{pgf\_adr\_inst\_gwosr}), at every $n$.
  \begin{enumerate}
  \item Witnessed truth refines truth in $\Mw$ (\isn{gwosr\_omv}), so
    the warrant is true in $\Mw$.
  \item \isn{pgf\_adr\_inst\_rga}: the instance at $\num n$ is true
    (\isn{omv\_Aapp\_inv}, then \isn{om\_hstep\_rev\_omv} through the
    $\beta$-step), it has no universal quantifier
    (\isn{adr\_afree\_matrix}), so it evaluates to true in \rga's
    evaluation semantics (\isn{om\_osr\_reflect}) and \rga derives it
    (\isn{rga\_complete\_open}).  Closed evaluation of the compiled
    application and of the instance code (\isn{ir\_cmp\_num2},
    \isn{ir\_mkAppS\_code}) turns it into $\snull \vdash_{\rga}
    \mathrm{Chk}(\num p, \ulcorner u\,\num n\urcorner)$ with $p$ the value of
    $F$ at $(n, n)$; the checker's genuineness (\isn{iChk\_genuine\_proves})
    gives an \rga proof of $u\,\num n$.
  \item \rga is sound for its certificate semantics, in the rule-by-rule
    form (\isn{pg\_rga\_gsem\_sound}), so $u\,\num
    n$ is witnessed-true in \rga's semantics
    (\isn{gs\_provable\_gwosr}).
  \item Certificates of a smaller step relation are certificates of a
    larger one (\isn{gwhev\_gwosr\_step\_mono}), so $u\,\num n$ is
    witnessed-true in the semantics of \rgaP.
  \end{enumerate}
  This is the instance chain of the soundness induction
  (\isn{adr\_adopt\_omv}) in the Gödel paper's appendix ``Adoption in
  detail'', subsection ``The soundness induction'',
  stopped one step earlier and continued through \rga's
  soundness for its certificate semantics.
\item \emph{The universal is witnessed-true.}  \isn{gwosr\_allT} at the
  head $\mathbf A$ (\isn{gwhev\_A}), the certificate $P'$ and the
  instances, at a step index above the code of $P'$, gives $\forall u$
  true; it is closed, so it is true under $\sigma$.  \qed
\end{enumerate}

\noindent
The premise of the adoption step enters only through its truth in the
semantics of \rgaP; the omega-soundness of \rgaP is not used (theory
\isn{PGF\_Check}).  The cone contains the checker's genuineness, omega
reflection, \rga's completeness at closed sentences and the refinement
of truth by witnessed truth; these are pinned by the test, which also
checks that \rga's omega-soundness and soundness, \rgaP's omega-soundness
and consistency are absent.  The disjunction, witness and fiction parts of \cref{cor:pf-adopt} are the generic theorems at this instance (\isn{pgf\_adr\_disj\_prop},
\isn{pgf\_adr\_not\_all\_witness}, \isn{pgf\_adr\_no\_fict}).

\begin{thm}[\igaP satisfies the rule-by-rule form of soundness; classical]
\label{lem:app-codes:adi}
\igaP is an instance of \isn{gsem\_sound} at its step relation
\isn{adi\_derives}, the extra steps being ground induction and the
adoption step.
\isastmt{pgf-adi-gsem-sound}
\thmnames{\isn{pgf\_adi\_gsem\_sound}}{}
\end{thm}

\noindent
This is the half of \cref{thm:pf-adopt} for \igaP.
\emph{Proof.}  The step relation \isn{adi\_derives} is \iga's step or
the adoption step keyed to \iga's checker \isn{iChkI}.  It is a
\isn{gstep\_gfix} (\isn{pgf\_adi\_gstep}): a step relation with \iga's
ground induction.  \isn{S\_split} splits \iga's step into \rga's step
and ground induction (\isn{gi\_step\_split}), so the extra steps are
ground induction (\isn{gfixStep}) and adoption.  The ground-induction
case is the generic case \isn{gsem\_gfix.gfix\_step\_gowsjt} of the
session \isn{IGA\_PGSem}, the soundness of ground induction for the
certificate semantics; the IGA paper~\cite{iga-paper} transcribes it in
its appendix ``The soundness case of ground induction'', paragraph
``The case for the certificate-grounded semantics'' (through
\isn{gfix\_gwosr\_ind\_par}).  The adoption case (\isn{pgf\_adi\_step\_gowsjt}) is the
proof of \cref{lem:app-codes:adr} with three replacements: the warrant
\isn{adiW} reads \iga's checker; the instances come from \iga's
checker's genuineness (\isn{iChkI\_genuine\_proves}) as \iga proofs
(\isn{pgf\_adi\_inst\_iga}); and they are witnessed-true by \iga's
soundness for its certificate semantics (\isn{gi\_gsem\_sound}) before the step monotonicity.
\qed

\noindent
With the generic completeness \isn{gs\_complete\_open} of the locale,
each adoption system derives from no hypotheses exactly the well-formed
formulas true in its certificate evaluation (\isn{pgf\_adr\_open\_iff},
\isn{pgf\_adi\_open\_iff}, instances of \isn{gsem\_sound.gs\_open\_iff});
and its step relation is primitive recursive on codes, so its
theorems are recursively enumerable and the system is proof-grounded
(\isn{pgf\_n2pr\_adr\_derives}, \isn{pgf\_adr\_entails\_re},
\isn{pgf\_adr\_pg\_re}, and the twins at \isn{adi}; theories
\isn{PGF\_CmpRec}, \isn{PGF\_RE}, \isn{PGF\_Enum}, \isn{PGF\_EnumPG}).
The step check decides ``the cited premise is the warrant at some
index tree'' by reading the compiled index off a fixed position of the
premise and testing, by a bottom-up recognizer with sixteen states,
that it is the compiled form of an index (\isn{pgf\_isCmp\_iff}).

\paragraph{The core and its membership.}  The definitions and laws of
the hereditarily enumerated core are transcribed in the sets paper's
appendix section ``The internal transitive core''~\cite{gset-paper}.
In brief: $D(x, n) = \mathrm{dcmp}\cdot x\cdot n\cdot 0$ (\isn{hcD}) reads
the code $x$ at step $n$; the value $1$ is a skip and $y + 2$ lists
$y$; $y \hcin x$ is $\exists n.\,D(x, n) = \Sx(\Sx\,y)$ (\isn{hcMem});
$\HC$ is the fixed point of one clause (\isn{trmHC}), introduced by
\isn{hc\_intro} from a body that, at every open step, is a skip
(\isn{hc\_br\_skip\_I}) or lists a member of $\HC$
(\isn{hc\_br\_mem\_I}); $\emptyset_{\HC}$ is the constant code of $1$
(\isn{hcEmpty}), in $\HC$ (\isn{hc\_empty}).  The halting family is
$\mathrm{ofam}(x) = \lambda y.\,\mathrm{sfiApp}\cdot\langle x, x\rangle\cdot
y = 0$ (\isn{ofam}): at $y$, the diagonal computation at $x$ has not
halted by step $y$; $\forall\,\mathrm{ofam}(x)$ is the never-halts
universal.

Let $e$ be the numeral value of $\emptyset_{\HC}$ (\isn{pgfE};
\isn{pgf2\_E\_num}: \rga derives $\emptyset_{\HC} = \num e$, by closed
evaluation of the constant code).  $G_2$ is the index tree $\mathrm{if}(\mathrm{sfiApp},
e + 2, 1)$ (\isn{pgfG2}), and $C(t)$ (\isn{pgfC2}) is the composition code
over $G_2$ and the constant code of $\langle t, t\rangle$.  At a number
$n$, $D(C(t), n) = \mathrm{cmp}(G_2)\cdot\langle t, t\rangle\cdot n$
(\isn{pgf2\_D}, by the decompiler laws \isn{dcmp\_sub\_open},
\isn{dcmp\_constCode}, \isn{dcmp\_2}, \isn{dcmp\_cmp\_eq}); so at the
numeral $\num x$ (\isn{pgf2\_D\_num}, \isn{pgf2\_D\_halt},
\isn{pgf2\_D\_run}):
\[
  D(C(\num x), n) = \Sx(\Sx\,\emptyset_{\HC}) \text{ if }
  \mathrm{sfiApp}\cdot\langle x, x\rangle\cdot n \neq 0,
  \qquad
  D(C(\num x), n) = \Sx\,0 \text{ if }
  \mathrm{sfiApp}\cdot\langle x, x\rangle\cdot n = 0 .
\]
These are \rga derivations at an open $n$, carried into every calculus
with \rga's rules by the cut transfer (\isn{g\_via2}).  The test
$\mathrm{sfiApp}\cdot\langle x, x\rangle\cdot n = 0$ is decided at every
number $n$ by \isn{ir\_eqTI} (the test is a number,
\isn{pgf\_t\_N\_g}); every proof below splits on it.

\begin{lem}[The four rules; classical, each conclusion a derivation in every calculus with \rga's rules]
\label{lem:app-codes:four}
At a well-formed $\Gamma$ and every $x$:
\begin{enumerate}
\item from $\Gamma \vdash \emptyset_{\HC} \hcin C(\num x)$, infer $\Gamma
  \vdash \neg\forall\,\mathrm{ofam}(x)$;
\item from $\Gamma \vdash \neg\forall\,\mathrm{ofam}(x)$, infer $\Gamma
  \vdash \emptyset_{\HC} \hcin C(\num x)$;
\item from $\Gamma \vdash \neg(\emptyset_{\HC} \hcin C(\num x))$, infer
  $\Gamma \vdash \forall\,\mathrm{ofam}(x)$;
\item from $\Gamma \vdash \forall\,\mathrm{ofam}(x)$, infer $\Gamma
  \vdash \neg(\emptyset_{\HC} \hcin C(\num x))$.
\end{enumerate}
(Rule~2 needs no well-formedness of $\Gamma$.)
\thmnames{\isn{pgf2\_mem\_E}, \isn{pgf2\_mem\_I}, \isn{pgf2\_nmem\_E}, \isn{pgf2\_nmem\_I}}{}
\end{lem}

\noindent
\emph{Proof.}  Write $t_n = \mathrm{sfiApp}\cdot\langle x, x\rangle\cdot n$
and $g_n = (t_n = 0)$.
\begin{enumerate}
\item Eliminate the membership (\isn{hc\_mem\_E}): at an extension
  $\Delta$ of $\Gamma$ and a number $n$ with $D(C(\num x), n) =
  \Sx(\Sx\,\emptyset_{\HC})$, split on $g_n$.  If $g_n$, then
  $D(C(\num x), n) = \Sx\,0$, so $\Sx\,0 = \Sx(\Sx\,\emptyset_{\HC})$,
  refuted by \isn{hc\_skip\_clash}.  If $\neg g_n$, a head step
  (\isn{pgf\_ofam\_step}: $\mathrm{ofam}(x)\cdot n$ head-reduces to $g_n$)
  gives $\neg(\mathrm{ofam}(x)\cdot n)$ (\isn{ir\_conv\_neg}), and
  \isn{ir\_not\_allI} refutes the universal.
\item Eliminate the refuted universal (\isn{ir\_not\_allE}): at the
  witness $v_0$ with $\neg(\mathrm{ofam}(x)\cdot v_0)$, the head step
  gives $\neg g_{v_0}$, so $D(C(\num x), v_0) = \Sx(\Sx\,\emptyset_{\HC})$,
  and membership introduction (\isn{hc\_mem\_I}) at $v_0$ concludes;
  the membership is closed (\isn{pgf2\_closed\_mem}), so the lift at the
  witness context changes nothing.
\item Universal introduction (\isn{wpI\_all}): at an extension $\Delta$
  and a number $j$, show $g_j$ by cases.  If $g_j$, done.  If $\neg g_j$,
  then $D(C(\num x), j) = \Sx(\Sx\,\emptyset_{\HC})$, so the membership
  holds (\isn{hc\_mem\_I}), against the premise carried to $\Delta$;
  \isn{ir\_negE} gives $g_j$.  Disjunction elimination on the decided
  $g_j$ closes.
\item The membership unfolds to $\neg\forall n.\,\neg(D(C(\num x), n) =
  \Sx(\Sx\,\emptyset_{\HC}))$ (\isn{hc\_mem\_unf}), so its negation is
  reached by double-negation introduction from the universal.  By
  \isn{wpI\_all}, at $\Delta$ and $j$: the premise gives $g_j$
  (\isn{ir\_univE}), hence $D(C(\num x), j) = \Sx\,0$; the decided equation
  $D(C(\num x), j) = \Sx(\Sx\,\emptyset_{\HC})$ is refuted from its own
  consequence (\isn{hc\_neq\_I}) by \isn{hc\_skip\_clash}.  \qed
\end{enumerate}

\begin{thm}[When the membership is derived decided; classical]
\label{lem:app-codes:hcB}
In every calculus with \rga's rules, at a well-formed $\Gamma$ and every
$x$: $\Gamma$ derives $\emptyset_{\HC} \hcin C(\num x)$ decided exactly
when it derives $\forall\,\mathrm{ofam}(x)$ decided; and $\Gamma \vdash
\HC\cdot C(\num x)$.
\isastmt{pgf2-mem-B-iff}
\isastmt{pgf2-in-HC}
\thmnames{\isn{pgf2\_mem\_B\_iff}, \isn{pgf2\_in\_HC}}{}
\end{thm}

\noindent
\emph{Proof.}  \emph{The equivalence.}  From the membership decided,
disjunction elimination: under the membership, rule~1 refutes the
universal; under its negation, rule~3 derives it; in both branches the
universal is decided (\isn{ir\_disjI1}, \isn{ir\_disjI2},
\isn{ir\_boolI}).  Conversely, from the universal decided: rule~4 under
the universal and rule~2 under its negation.  The extended contexts are
well formed (\isn{wfc\_finsertI}).

\emph{Membership in the core.}  \isn{hc\_intro} has as premises that $C(\num x)$ is a
number (\isn{pgf2\_C\_N}) and the body at every open step $n$
(\isn{hc\_body\_I}).  Split on $g_n$.  If $g_n$, the branch is a skip
(\isn{hc\_br\_skip\_I} with $D(C(\num x), n) = \Sx\,0$).  If $\neg g_n$,
the branch lists $\emptyset_{\HC}$ (\isn{hc\_br\_mem\_I} with $D(C(\num
x), n) = \Sx(\Sx\,\emptyset_{\HC})$), which is in $\HC$ at the extended
context (\isn{hc\_empty}).  \qed

\noindent
These two results and \cref{lem:app-codes:four} use \rga's
completeness at closed sentences for the numeral evaluation of the
codes (through \isn{pgf2\_E\_num} and the pair code); the test theory
\isn{PGF\_Check} checks that no listed arithmetic-totality rule, bivalence
rule, soundness or consistency theorem is in their cones.

\begin{thm}[A membership that is not derived decided; classical]
\label{lem:app-codes:hcund}
In every calculus with \rga's rules that does not derive
$(\forall\,\mathrm{ofam}(x))\,\mathsf B$ from no hypotheses, the membership
$\emptyset_{\HC} \hcin C(\num x)$ is not derived decided from no
hypotheses, while both codes are derived to be in $\HC$.  At \rga there
is such an $x$ outside the diagonal halting set, and \rga does not
certify the membership family.
\isastmt{pgf2-hcMem-undecided}
\isastmt{pgf2-rga-hcMem-undecided}
\thmnames{\isn{pgf2\_hcMem\_undecided}, \isn{pgf2\_rga\_hcMem\_undecided}}{}
\end{thm}

\noindent
With \cref{lem:app-codes:hcB} and the instance at \iga\ in the proof
below, this is \cref{thm:pf-hc}.
\emph{Proof.}  \emph{Generic form}, in every calculus with \rga's rules:
at the empty (well-formed) context, \cref{lem:app-codes:hcB} turns the
assumption into the undecidedness of the membership, and \isn{hc\_empty}
and \isn{pgf2\_in\_HC} give the two memberships in $\HC$.

\emph{At \iga} (\isn{pgf2\_iga\_hcMem\_undecided}).  The theorem
\isn{gi\_halting\_undecided}, mechanized in theory \isn{RE\_IGA} and
stated in the IGA paper's appendix ``The ordinal: stage-indexed
soundness'', paragraph ``IGA and the halting family''~\cite{iga-paper},
gives $x \notin \mathrm{diagK}$ with $\snull \nvdash_{\iga}
(\forall\,\mathrm{ofam}(x))\,\mathsf B$.  It is proved through the
abstract obstruction \isn{cert\_sem\_gap} at the semantics ``derivable
in \iga'', from \iga's witness property (\isn{gi\_not\_all\_witness}),
its $\Pi_1$-soundness for the halting family (\isn{gi\_ouniv\_sound})
and the recursive enumerability of its derivability
(\isn{gi\_entails\_re}, through \isn{renp\_ent\_ouniv}), and then the
disjunction property (\isn{gi\_disj\_prop}).  The $\Pi_1$-soundness
comes from \iga's consistency for its certificate semantics
(\isn{gi\_consistent\_gsem}, by \isn{gi\_contra}) together with \rga's
refutation of the false numeral instances of the family
(\isn{ofam\_inst\_refute}).  So the witness property, the $\Pi_1$-soundness and the disjunction
property come from \iga's
soundness for its certificate semantics (\isn{gi\_gsem\_sound}); the
enumerability does not.  The
generic form at
\iga's calculus (\isn{gi\_gcalc}) gives the membership clauses.  The
family $\lambda y.\,(\emptyset_{\HC} \hcin C(y))$ (\isn{pgfFam2}) is not
certified (\isn{pgf2\_hcMem\_not\_cert}): \iga does not derive
$\forall v.\,(\mathrm{pgfFam2}\cdot v)\,\mathsf B$, because the instance at
$\num x$ head-reduces in one step to the undecided membership
(\isn{pgf2\_fam\_step}, \isn{pg\_cert\_not\_gap\_step}); the locale
instance is \isn{gi\_gsem\_sound}.

\emph{At \rga.}  The same $x$: \rga's derivations are \iga's
(\isn{pg\_iga\_embed}), so \rga does not derive the never-halts universal
decided either, and the generic form at \rga's calculus gives the
membership clauses; non-certification is
\isn{pgf2\_hcMem\_not\_cert} at the instance \isn{pg\_rga\_gsem\_sound}.
\qed

\noindent
The first family (\isn{pgfC}, \isn{pgfG}, with the value $2$ in place of
$e + 2$) has the same four rules and equivalence, with the number $0$ in
place of $\emptyset_{\HC}$, by the same proofs (\isn{pgf\_mem\_E} to
\isn{pgf\_mem\_B\_iff}, \isn{pgf\_iga\_hcMem\_undecided},
\isn{pgf\_rga\_hcMem\_undecided}).  The number $0$ is not the core's
empty set, and the code is not shown to be in $\HC$; the statements
about this family are about $0 \hcin \mathrm{pgfC}(\num x)$ only.

\paragraph{Lemmas a re-mechanization needs.}  For the reading: the
decoding identity (\cref{lem:app-codes:decode}) and the syntactic laws
of the relation at an abstract former; the substitution transfer
(\cref{lem:app-codes:via}) and the machine's joinability laws; the
introduction and elimination of the product clause
(\cref{lem:app-codes:piI,lem:app-codes:piE}); saturation
(\cref{lem:app-codes:sat}); the induction along numerals at a fresh
variable (\cref{lem:app-codes:recP}); the decidedness of the matrix and,
under arithmetic totality, of every relation instance
(\cref{lem:app-codes:matB,lem:app-codes:perB}).  For the values: \rga's
witness property, consistency and functionality of values, or, in an
omega-sound host, the five connecting facts of \isn{GMA\_Omega}.  For
the frontier: the four membership rules, the instance chain of the
adoption step, and the generic theorems of \isn{gsem\_sound}.

\section{The Strict Rule-Implication: Proofs}
\label{sec:app-rimp}

\providecommand{\rmF}[3]{F_{#1}(#2;\,#3)}		%
\providecommand{\rmA}[2]{\mathrm{ante}_{#1}(#2)}	%
\providecommand{\rmok}[1]{\mathrm{ok}_{#1}}		%
\providecommand{\rmW}{W_{E}}				%
\providecommand{\rmhs}{\mathrel{\leadsto_{E}}}		%
\providecommand{\rmc}[1]{\mathsf{c}_{#1}}		%
\providecommand{\rmV}[2]{\mathrel{\Downarrow^{#1}_{#2}}}	%
\providecommand{\rmH}[2]{\mathrel{\rightarrowtail^{#1}_{#2}}}	%

This appendix gives the proofs behind \cref{sec:rimp}: the parameters
of the mechanized statements, with the general order package
(Appendix~\ref{sec:app-rimp:param}), the soundness
(at a valued order package) and the completeness of \rgaRI\ at every
table $T$ for the extended certificate evaluation, with their
consequences (Appendices~\ref{sec:app-rimp:host}
to~\ref{sec:app-rimp:control}; the proof-groundedness of the host,
\cref{thm:sri-pgh}, is at the end of
Appendix~\ref{sec:app-rimp:cons}), the type-layer table, the third instance and
its value and consistency theorems (Appendices~\ref{sec:app-rimp:tab}
to~\ref{sec:app-rimp:curry}), and enumerability, uniformity and
undecidability (Appendices~\ref{sec:app-rimp:re}
to~\ref{sec:app-rimp:direct}), with the non-recursiveness of every set
that contains \rga's theorems and no expression together with its
negation and its instance at the hosts
(Appendix~\ref{sec:app-rimp:rosser}).  The theorems of
\cref{sec:rimp:price} have no unit here.  The sources are the sessions
\isn{RGA\_SRI}, \isn{GML\_SRI} and \isn{GML\_SRI\_RE}, with
\isn{SIGA\_Meta} and \isn{SIGA\_Meta\_Host0} for \cref{thm:sri-pgh},
and, for
Appendix~\ref{sec:app-rimp:rosser}, the theory \isn{RGA\_Rosser\_Sep}
of session \isn{RGA} with the instance \isn{RKR\_Rosser} of
\isn{GML\_SRI\_RE}.

Appendices~\ref{sec:app-rimp:host} to~\ref{sec:app-rimp:control} prove
the host's general theory in the locales of the mechanization, which
the main text applies with no extra step.  The companion
paper~\cite[appendix ``Proofs'', subsections ``Soundness and consistency of the host'' and ``Completeness and the value congruence'']{siga-paper}
proves the same mechanized facts and adds the soundness obligation of
its fixed-point rule and that rule's case.
The two write-ups transcribe one mechanized proof, and this appendix keeps
its own so that the paper can be read alone.  For substitution, head
steps and value congruence, which this appendix sketches, the companion
paper's transcript is the fuller one.
Appendices~\ref{sec:app-rimp:re} and~\ref{sec:app-rimp:gap} are the
forms with no extra step of the companion paper's enumerability and gap
results~\cite[``Enumerability and the gap'']{siga-paper}, whose generic
mechanized proofs follow the ones given here.  The subsections with a
counterpart there name it at their main statement.  The rest is this
paper's own: the certificate interface, the agreement of levels and
ranks, the type-layer table, the third instance, values and consistency,
the fixed point at the product former, the universal table's simulation
and uniformity, non-recursiveness and the direct route.

The theories \isn{RK\_Eval}, \isn{RK\_Compl}, \isn{RK\_Subst},
\isn{RK\_HStep}, \isn{RK\_Cong}, \isn{RK\_Truth} and \isn{RK\_Step}, and the
42 rule lemmas of \isn{RK\_Host}, follow \rga's own proof (its
certificate-parametric evaluation \isn{RGA\_GSem} and its rule table) at the
extended signature, with the constants renamed, the side conditions moved to
that signature and the new cases added; the cases that come from \rga\ are
those of \rga's soundness and completeness proofs, which the companion paper
on \rga~\cite{rga-paper} transcribes in its appendices ``Soundness in
Detail'' and ``Completeness in Detail'' (the latter for \rga's plain
evaluation, whose completeness proof has the same cases;
Appendix~\ref{sec:app-rimp:compl}).  For that material this appendix is a
\emph{structured sketch}: it states each induction and its motive and writes
the new cases in full.  The ported text is proved again at the extended
signature, not cited: the test theory \isn{RK\_Check2} checks at build time
that the cones of the soundness and consistency theorems contain no fact of
the theories \isn{RGA\_Semantics}, \isn{RGA\_Complete}, \isn{RGA\_Sound} and
\isn{RGA\_GSem} or of a theory whose name begins with \isn{RGA\_Omega},
except syntactic facts about \rga's head shapes, the closedness of
numerals and the rule induction of \rga's witnessed evaluation (through
which a value in \rga's evaluation is shown to be a value in the host's,
\isn{sri\_rga\_value}; Appendix~\ref{sec:app-rimp:levels}), and none of a
list of fifteen soundness and evaluation facts of \rga.  The new parts are
written in full: the two rules and their soundness cases, the new clause in
completeness, the guard discipline and the levels, the
universal-introduction case of the step lemma,
and everything from Appendix~\ref{sec:app-rimp:control} on, except the
generated detector theories, the enumerability of the universal table
(\isn{rku\_tab\_re}) and the direct route, which are structured sketches as
marked.

\paragraph{Notation.}
$E$ is a set of operator codes (the \emph{extension constants}), $\rmc{k}$
the constant $k$ as an expression (\isn{sri\_c}), $\rmW$ well-formedness at the
signature of \rga extended by $E$ (\isn{wftx}), and $\rmhs$ the head step at
that signature (\isn{hstepx}: \rga's $\beta$, recursor and spine steps with
side conditions at $\rmW$).  For a predicate $P$ on codes, $\rmok{P}(t)$
(\isn{sri\_ok}~$E~P~t$) says that every extension constant occurring in $t$
satisfies $P$.  An \emph{application spine} $h \cdot u_1 \cdots u_n$ is
\isn{app\_spine}~$h~[u_1, \dots, u_n]$.  Substitution of $\sigma$ in $t$ is
written $t\sigma$, $\uparrow\! t$ is the lift of $t$ by one binder, and
$\num{n}$ is the numeral of $n$; for a list $\vec n = [n_1, \dots, n_m]$,
$\num{\vec n}$ is the list of numerals.  The value $1$ is truth and $0$
falsity (\isn{encode\_bool}).  $P : \Gamma \vdash c$ says that the proof list
$P$ is valid and its head is the judgment $\Gamma \vdash c$
(\isn{prf\_derives.proves}); $\quo{P}$ is the code of $P$; ``$P$ contains
$\Gamma \vdash c$'' means that the judgment is an entry of $P$.  Inside the
host locale $\vdash$ is the host's entailment and $\vdash_{\mathrm{RGA}}$ is
\rga's.  The spine $\rmF{k}{\vec t}{b}$ is called a \emph{rule-implication}
throughout; the word \emph{former} is used only from
Appendix~\ref{sec:app-rimp:tab} on, in the sense of
Appendix~\ref{sec:app-codes}: the function that the product clause of the
reading applies.

\subsection{The parameters of the mechanized statements}
\label{sec:app-rimp:param}

The Isabelle development states the package of \cref{sec:rimp:pkg} with
three parameters that this paper uses at one value each: the
comparison of the table condition (the \emph{order package}; this
paper uses the numeral order), a list of \emph{side premises} of the
introduction rule (empty in this paper), and the extra step (none in
this paper; \cref{sec:rimp:pkg}).  This subsection states the first
two, which \cref{sec:rimp} only names, and gives the key to the
parameters and identifiers that the printed Isabelle statements of
\cref{sec:rimp:pkg} show.  The definitions are printed in full in
Appendix~\ref{sec:app-rimp:host}.

\paragraph{The order package.}  The guard discipline of \cref{sec:rimp:pkg} compares the
values of level slots by the order of the natural numbers.  The
mechanization states the table condition, and every fact that depends
on it, for a comparison that is a parameter of the table.

\begin{defi}[Order packages]
\label{def:sri-ord}
An \emph{order package} gives, for every rank $r$, a \emph{comparison}
$R_r$ (\isn{sR}~$r$), which is an expression of \rga's language, and a
relation $\prec_r$ on the natural numbers (\isn{slt}~$r$, a relation of
HOL), the \emph{reading} of the comparison.
\begin{itemize}
\item The predicate \isn{sri\_ord} asks that every comparison be closed
  and well formed.  Apart from the guard and
  accessibility conditions, which mention the package, a table asks no
  more of it.
\item A package is \emph{valued} (\isn{sri\_ordv}) when, in addition,
  every reading $\prec_r$ is irreflexive, transitive and negatively
  transitive (if neither $x \prec_r y$ nor $y \prec_r z$, then not $x
  \prec_r z$), no number is $\prec_r 0$, and for all numbers $a$ and $b$
  the application $R_r \cdot \tofn a \cdot \tofn b$ has, in \rga's
  certificate evaluation (\cref{sec:rimp:eval}), the truth value of $a
  \prec_r b$.  The reading is not assumed to be well founded.
\item The \emph{numeral order} is the package that has, at every rank,
  the order $<$ of the natural numbers as its reading and the
  expression $R_<$ of the guard discipline (\cref{sec:rimp:pkg}) as
  its comparison.
\end{itemize}
At a package, the guard discipline for a rank $r$ has the comparison
guard $\neg(R_r \cdot v \cdot \tofn\beta) \lor \varphi$, and ``below
$\beta$'' means $\prec_r \beta$.  Levels are ordered with the rank
first, by $<$; two levels of one rank $r$ are ordered by $\prec_r$,
restricted to the pairs whose upper member lies in the accessible part
of $\prec_r$ (the numbers from which no infinite descending
$\prec_r$-sequence starts).  This order of levels is well founded at
every package (\isn{sri\_lex\_wf}).  The table predicate has one more
condition, the \emph{accessibility condition}, for every constant $k$
of positive arity: the reading $\prec_{\rklv(k)}$ is well founded; or,
at every slot list, the antecedent of $k$ is a conjunction whose first
conjunct says that the level slot is accessible for the comparison
$R_{\rklv(k)}$, by an expression of \rga\ built from that comparison
(\isn{sri\_acc}); or the antecedent of $k$ at numeral slots mentions
only constants of rank below $\rklv(k)$.
\isastmt{sri-ord-def}
\thmnames{\isn{sri\_ord}, \isn{sri\_ordv}}{In full in Appendix~\ref{sec:app-rimp:host}.  This is the companion paper's definition, where the numeral order is the numeral package~\cite[definition ``Order package'']{siga-paper}.}
\end{defi}

\begin{thm}[The numeral order is a valued package, with the lexicographic order of levels; classical]
\label{thm:sri-ord}
The numeral order is a valued package.  At the numeral order the
notions of \cref{def:sri-ord} are the ones described in
\cref{sec:rimp:pkg}.  The
guard is the guard of the discipline there; the order of levels is the
lexicographic order of pairs of numbers, the rank first, which Isabelle
prints as \isn{less\_than}~\texttt{<*lex*>}~\isn{less\_than}; and the accessibility
condition holds by its first alternative, so the table predicate
amounts to the four conditions of \cref{def:sri-tab}.
\isastmt{sri-ordv-num}
\isastmt{sri-lex-num}
\thmnames{\isn{sri\_ordv\_num}, \isn{sri\_lex\_num}}{In full in Appendix~\ref{sec:app-rimp:host}.  The companion paper states that the numeral package is valued, in its text after the definition~\cite[definition ``Order package'']{siga-paper}.}
\end{thm}

\noindent
The general package is a mechanized generalization with no application
in this paper.  Every table of the paper is used at the numeral order,
and no antecedent here has an accessibility conjunct.  Some theorems
of \cref{sec:rimp} are stated for every package, or for every valued package, as
the mechanization states them; the paper uses their instances at the
numeral order only, and it attaches no measure of strength to a
package.
In \cref{sec:rimp}, from the paragraph on the comparison in
\cref{sec:rimp:pkg} on, \emph{table}, \emph{guarded} and \emph{level} are meant
at the numeral order, and ``at every table'' means at every table at
the numeral order; $\rgaRI$ is the system at such a table $T$.  The
printed Isabelle statements keep the parameters \isn{slt} and
\isn{sR}: at the numeral order a premise
\isn{sri\_ord}~\isn{sR} is \isn{sri\_ord\_num}, and a premise
\isn{sri\_ordv}~\isn{slt}~\isn{sR}, which the soundness theorem and the
theorems proved through it carry, is \isn{sri\_ordv\_num}.
Appendix~\ref{sec:app-rimp:host} prints the definitions in
full, with two facts about packages that
this paper does not use: a table depends on its package only at the
ranks of its constants (among packages with closed, well-formed
comparisons), and tables at two packages with disjoint constants and
disjoint ranks unite.

\paragraph{Side premises and the valued host.}  Two more features of the mechanization show in the printed Isabelle
statements.  The first is a further parameter of the formal locale
\isn{sri\_host} of the host (\cref{sec:rimp:pkg,defi:app-rimp:host}),
\isn{bnd}: for each constant
and slot list, a list of \emph{side premises} that the introduction
rule (\cref{thm:sri-rules}) also asks to be derivable.  The host of this paper is the
instance at the empty list, the locale \isn{sri\_host0}, in which the
introduction rule is the one stated in \cref{thm:sri-rules} and asks nothing more; other
instances are used elsewhere in the formal development, for restricted
variants of the rule.  The step relation, and the evaluation, the
level table and the soundness invariant defined over it, are constants
of the locale that take the parameter as an argument, after the extra
step.  The printed Isabelle statements that spell out any of them
therefore show the term $(\lambda\_\ \_.\ [\,])$, the function whose
value is the empty list everywhere, in that position; a statement
printed in locale form that holds at every instance shows the variable
\isn{bnd} there.
The second is the valued package: the locale \isn{sri\_hostv} is the
host at a valued package, and
\isn{sri\_hostv0} is its instance at the empty list; the facts
about the evaluation that use the value of the comparison are stated
there (level-down in the former; the soundness theorem,
\cref{thm:sri-sound}, over
the latter), and the host at the numeral order is an instance.

\paragraph{A key to the generated statements of \cref{sec:rimp:pkg}.}
In \cref{def:sri-tab,thm:sri-tab}: the Isabelle predicate \isn{sri\_tab} has two more parameters,
\isn{slt} and \isn{sR}, the order package of \cref{def:sri-ord}; the
tables of this paper are the tables at the numeral order, which
Isabelle prints as \isn{sri\_nlt}, \isn{sri\_nR}, and the four
conditions are the four premises of \isn{sri\_tab\_numI}.  The statements
generated for them are the slot
level, the fourth condition as the host's facts use it (stated for any
package), and the four conditions at the numeral order;
\isn{trm\_num} is the numeral, and the two empty sets are explained in
\cref{defi:app-rimp:gd}.  In \cref{thm:sri-tab-lv}:
\isn{sri\_ok}~$E~P~t$ says that every constant of $E$ that
occurs in $t$ satisfies $P$, and \isn{wftx}~$E$ is well-formedness at
the extended signature.  In \cref{thm:sri-empty}: the generated lines
show the empty list of side premises, the term $(\lambda\_\ \_.\
[\,])$ described above.

\subsection{The host and its two rules}
\label{sec:app-rimp:host}

\begin{defi}[The order package: the Isabelle predicates]
\label{defi:app-rimp:ord}
An \emph{order package} is a pair $(\isn{slt}, \isn{sR})$: for every rank
$r$, a relation $\isn{slt}~r$ on the natural numbers, written $\prec_r$ (the
\emph{reading}), and an expression $\isn{sR}~r$ of \rga's language, written
$R_r$ (the \emph{comparison}).  The locale \isn{sri\_ord} asks that every
comparison be closed and well formed in \rga's signature; its predicate
mentions only the comparisons.  The locale \isn{sri\_ordv}, the \emph{valued}
package, adds five assumptions, each at every rank $r$: $\prec_r$ is
irreflexive (\isn{sri\_lt\_irrefl}), transitive (\isn{sri\_lt\_trans}) and
negatively transitive (\isn{sri\_lt\_ntrans}); no number is $\prec_r 0$
(\isn{sri\_lt\_zero}); and for all numbers $a$, $b$ the application $R_r \cdot
\num{a} \cdot \num{b}$ has, at some step index of \rga's witnessed
evaluation \isn{wosr}, the truth value of $a \prec_r b$ (\isn{sri\_R\_val}).
Well-foundedness of $\prec_r$ is not among the assumptions.
\isastmt{sri-ord-def}
\isastmt{sri-ordv-def}
\isastmt{sri-ordv-axioms-def}
\noindent
The \emph{numeral order} is the package $(\isn{sri\_nlt}, \isn{sri\_nR})$
that has, at every rank, the order $<$ of the natural numbers as its reading
and the closed expression \isn{sri\_ltR} as its comparison.  The application
$\isn{sri\_ltR} \cdot a \cdot b$ at well-formed $a$ and $b$ reduces in two head steps to
\isn{sri\_ltT}~$a~b$, the equation $(\Sx\,a) \mathbin{\dot-} b = 0$ of \rga,
with $\dot-$ the truncated subtraction.  The numeral order is a valued
package; its value assumption is proved from the rules of \rga's witnessed
evaluation (\isn{sri\_ltR\_wosr}).
\isastmt{sri-ltR-def}
\isastmt{sri-ord-num}
\isastmt{sri-ordv-num}
\thmnames{\isn{sri\_ord}, \isn{sri\_ordv}}{}
\end{defi}

\noindent
The package is a mechanized generalization with no application in this
paper.  Every table that the paper constructs is a table at the numeral
order, and \cref{sec:rimp} is written for that order.  This appendix states
the definitions at a package, as the sources do, since the printed statements
carry the parameters \isn{slt} and \isn{sR}; it writes $\prec$ for the
reading at the rank at hand, which at the numeral order is $<$.  The proofs
of Appendix~\ref{sec:app-rimp:levels} are written for the numeral order, and a
remark after them says what the mechanized proof adds at a general valued
package.  Where a printed statement has a premise
\isn{sri\_ord}~\isn{sR} or \isn{sri\_ordv}~\isn{slt}~\isn{sR}, the paper's
instance discharges it by \isn{sri\_ord\_num} or \isn{sri\_ordv\_num}.

\begin{defi}[The table]
\label{defi:app-rimp:tab}
A \emph{table} at an order package is a quadruple $(E, \mathrm{ar},
\mathrm{lv}, \mathrm{ante})$:
a set $E$ of operator codes, an arity and a \emph{rank} $\mathrm{lv}(k)$ for
each code (the Isabelle name is \isn{lv}), and a HOL
function $\mathrm{ante}$ from a code and a list of expressions (the
\emph{slots}) to an expression (the \emph{antecedent}).  Slot~$0$ of a
constant of positive arity is its \emph{level slot}.  The locale
\isn{sri\_tab} extends \isn{sri\_ord}, so the comparisons of the package are
closed and well formed, and it has five conditions, the
first three for $k \in E$ and a slot list $\vec t$ of length
$\mathrm{ar}(k)$, the fourth for $k \in E$ and a list $\vec n$ of
$\mathrm{ar}(k)$ numbers, the fifth for $k \in E$ of positive arity:
(1)~$10 \le k$, so that no extension constant is an operator code of \rga
(\isn{E\_code}); (2)~$\rmA{k}{\vec t}\sigma = \rmA{k}{\vec t\sigma}$ for every
substitution $\sigma$ (\isn{ante\_subf}); (3)~if every slot satisfies $\rmW$,
so does the antecedent (\isn{ante\_W}); (4)~the \emph{table condition}
(\isn{ante\_gd}): the antecedent $\rmA{k}{\num{\vec n}}$ at numeral slots is
guarded, in the sense of \cref{defi:app-rimp:gd}, for the rank
$\mathrm{lv}(k)$ and the \emph{slot level} $\mathrm{sv}(k, \vec n)$
(\isn{sri\_sv}), which is the head of $\vec n$ when $\mathrm{ar}(k) > 0$ and
$0$ otherwise, with both variable sets empty; (5)~the \emph{accessibility
condition} (\isn{ante\_acc}), a disjunction of three alternatives: the
reading $\prec_{\mathrm{lv}(k)}$ is well founded; or for every slot list
$\vec t$ of length $\mathrm{ar}(k)$ the antecedent $\rmA{k}{\vec t}$ is a
conjunction whose first conjunct is $\isn{sri\_acc}~(R_{\mathrm{lv}(k)}) \cdot
t_1$, the accessibility expression of the rank's comparison at the level
slot; or for every $\vec n$ of length $\mathrm{ar}(k)$ every extension
constant in $\rmA{k}{\num{\vec n}}$ has rank below $\mathrm{lv}(k)$.  Here
\isn{sri\_acc}~$Q$ is the fixed point, by \rga's fixed-point combinator, of
$\lambda p.\,\lambda a.\ \mathbf A \cdot \lambda y.\ (\neg(Q \cdot y \cdot a)
\lor p \cdot y)$, which says of $a$ that every $y$ below $a$ in the
comparison $Q$ is accessible.  Conditions (1) to~(5) are the definition
\isn{sri\_tab\_axioms\_def}, which states (4) with the slot level unfolded
and prints well-foundedness as \isn{wf\_on}~$\mathbb{N}$.
Condition~(4) is also displayed in the form in which the host's facts use it
(\isn{sri\_ante\_gd}; \isn{trm\_num}~$n$ is the numeral of $n$):
\isastmt{sri-tab-def}
\isastmt{sri-tab-axioms-def}
\isastmt{sri-sv-def}
\isastmt{sri-ante-gd}
\noindent
At the numeral order, and at every package of \isn{sri\_ord} whose readings
are well founded,
condition~(5) holds by its first alternative, so conditions (1) to~(4)
give a table (\isn{sri\_tab\_wfI}, \isn{sri\_tab\_numI}).  These are the four
conditions of \cref{def:sri-tab}:
\isastmt{sri-tab-numI}
\noindent
No table of this paper uses the second alternative of condition~(5).  At a
table that did, the elimination rule at a constant of the rank would need a
derivation of the accessibility conjunct together with the rest of the
antecedent.
\thmnames{\isn{sri\_tab}}{}
\end{defi}

\noindent
Among packages with closed, well-formed comparisons, a table depends on
its package only at the ranks of its constants
(\isn{sri\_tab\_pkg\_cong}, by the same property of the guard judgment,
\isn{sri\_gd\_pkg\_cong}).  Two packages mix rank by rank into a package,
and two valued packages into a valued one
(\isn{sri\_mix}~$P$ takes the first package at the ranks satisfying $P$ and
the second elsewhere; \isn{sri\_ord\_mix}, \isn{sri\_ordv\_mix}).  So two
tables at two packages, with disjoint constant sets and disjoint sets of
ranks, unite to a table at the mixed package (\isn{sri\_un\_tab\_mix}, where
\isn{sri\_un}~$E_2$ takes the second table's datum at the constants of $E_2$
and the first table's elsewhere; Isabelle prints the two packages and
tables as \isn{slt1.0}, \isn{sR1.0}, \isn{E1.0} and so on).  The paper uses
none of these facts.
\isastmt{sri-tab-pkg-cong}
\isastmt{sri-ordv-mix}
\isastmt{sri-un-tab-mix}

\noindent
The \emph{rule-implication} is $\rmF{k}{\vec t}{b} \ldef \rmc{k} \cdot t_1
\cdots t_n \cdot b$ (\isn{sri\_F}), the constant applied to the slots and then to the
\emph{body} $b$.  Its syntactic laws are immediate inductions on the slot
list: $\rmF{k}{\vec t}{b}\sigma = \rmF{k}{\vec t\sigma}{b\sigma}$
(\isn{sri\_F\_subf}); $\rmW(\rmF{k}{\vec t}{b})$ exactly when $k \in E$ and
the slots and the body satisfy $\rmW$ (\isn{wftx\_rk\_F}); a rule-implication is never
well formed in \rga's own signature (\isn{sri\_F\_not\_wft}).  At numeral
slots the antecedent is closed under
substitution (\isn{sri\_ante\_closed\_num}, from condition~(2)).

\begin{defi}[The guard discipline]
\label{defi:app-rimp:gd}
The judgment
\isn{sri\_gd}~\isn{slt}~\isn{sR}~$E~\mathit{rk}~\mathrm{ar}~r_0~\beta~N~M~t$
says
that the expression $t$ is \emph{guarded} for the rank $r_0$ and the slot
level $\beta$, at the order package $(\isn{slt}, \isn{sR})$ and the constants
$E$ with rank function $\mathit{rk}$ and
arities $\mathrm{ar}$.  The judgment reads the package only at the rank
$r_0$; write $\prec$ for $\isn{slt}~r_0$ and $R$ for $\isn{sR}~r_0$, and say
that $n$ is \emph{below} $\beta$ when $n \prec \beta$.  At the numeral order
$\prec$ is $<$ and $R$ is \isn{sri\_ltR}.  Variables are de Bruijn indices.  $N$ is the set of
variables of $t$ that are bound directly by a universal quantifier or by a
numeral instance of one, so that the evaluation instantiates them with
numerals only; $M$ is the set of \emph{marked} variables, those known to
stand for numbers below $\beta$.  The table condition asks for the judgment
at $N = M = \emptyset$.  An expression $a$ is \emph{low}
(\isn{sri\_low}~$(\prec)~\beta~M~a$) when it is a variable in $M$ or a
numeral below
$\beta$.  The comparison of two expressions $a$ and $b$ is the application
$R \cdot a \cdot b$.  At a valued package its value at numerals $\num{a}$
and $\num{b}$, in every evaluation of the host, is the truth value of $a
\prec b$ (\isn{sri\_R\_val\_host}; Appendix~\ref{sec:app-rimp:levels}); at
the numeral order the application reduces to the equation
\isn{sri\_ltT}~$a~b$ of \cref{defi:app-rimp:ord}, whose value is the truth
value of $a < b$ (\isn{sri\_ltT\_val}).  In the
clauses,
\isn{trmOpr}~$\mathit{op}~\mathit{nb}~\mathit{ts}$ is the node of the
operator $\mathit{op}$ binding $\mathit{nb}$ variables over the arguments
$\mathit{ts}$, so that \isn{trmOpr}~$j~0~[\,]$ is the constant $j$;
\isn{sri\_shs}~$\mathit{nb}$ shifts a set of indices by $\mathit{nb}$; and
Isabelle prints the rank $r_0$ as \isn{r0.0}.  The judgment is inductive,
with ten clauses.

\smallskip\noindent
(1) \isn{gd\_var}: a variable is guarded.
\isaline{sri-gd}{1}
\noindent
(2) \isn{gd\_opr}: a node is guarded when its operator, if it is a constant
of $E$, has rank below $r_0$, and its arguments are guarded with the two
sets shifted past the node's binders.  Every constructor of \rga is such a
node (application, $\lambda$, the connectives, the numerals), so this clause
lets constants of lower rank occur anywhere, and a variable bound by a
$\lambda$ that is not a universal's is in neither set.
\isaline{sri-gd}{2}
\noindent
(3) \isn{gd\_all}: a universal is guarded when its body is, with the bound
variable added to $N$, unmarked.
\isaline{sri-gd}{3}
\noindent
(4) \isn{gd\_inst}: the same for a numeral instance $(\lambda b) \cdot
\num{n}$ of a universal's body.
\isaline{sri-gd}{4}
\noindent
(5) \isn{gd\_sp}: a constant of rank exactly $r_0$ and positive arity is
guarded when it is applied to a low argument, which then sits in its level
slot.  This is the only clause that admits a constant of the rank $r_0$ in
a part of the expression that is checked; in clauses (7), (9) and~(10) a
right disjunct of which nothing is asked may contain any constant.
\isaline{sri-gd}{5}
\noindent
(6) \isn{gd\_lt}: a comparison guard is a disjunction whose left disjunct is
$\neg(R \cdot v \cdot \num{\beta})$, with a variable $v \in N$ and the
numeral of the slot level as the bound; the guard marks $v$ in the right
disjunct.  The clause recognizes this application of the package's
comparison and no other encoding of it.
\isaline{sri-gd}{6}
\noindent
(7) \isn{gd\_ltn}: a comparison guard at a numeral $\num{n}$ asks the right
disjunct to be guarded only when $n \prec \beta$; when $n$ is not below
$\beta$ (at the numeral order, when $\beta \le n$) the left
disjunct is true at a valued package and nothing is asked.
\isaline{sri-gd}{7}
\noindent
(8) \isn{gd\_eq}: an equality guard between a variable of $N$ and a low
expression marks the variable in the right disjunct, transferring the mark.
\isaline{sri-gd}{8}
\noindent
(9) \isn{gd\_eqs}: an equality guard between a numeral $\num{m}$ and a
marked variable asks the right disjunct to be guarded only when $m \prec
\beta$.
\isaline{sri-gd}{9}
\noindent
(10) \isn{gd\_eqn}: an equality guard between two numerals asks the right
disjunct to be guarded only when the numerals are equal.
\isaline{sri-gd}{10}
\thmnames{\isn{sri\_gd}}{This is the companion paper's guard judgment~\cite[definition ``Guarded term'']{siga-paper}.}
\end{defi}

\noindent
Clauses (1), (2), (3), (5), (6) and (8) describe the antecedents one writes.
Clauses (4), (7), (9) and (10) exist so that the judgment is closed under
the numeral instances that the evaluation forms.  The evaluation's clauses
for a universal $\mathbf A \cdot \lambda b$ evaluate the instances
$(\lambda b) \cdot \num{n}$, which is clause~(4), and then the
$\beta$-instance of $b$ at $\num{n}$, in which a guard of clause~(6) at the
bound variable has become a guard at a numeral, clause~(7), and a guard of
clause~(8) has become one of clauses (9) and~(10), according to whether its
low side is a marked variable or a numeral.  When the numeral is below
$\beta$ (in clause~(10), equal to the other numeral), the mark was
justified and the right disjunct stays guarded.  Otherwise the left
disjunct is true, nothing is asked of the right disjunct, and the
evaluation restricted to lower levels takes the left one.  The level-down
theorem
(\cref{thm:app-rimp:levels}) is an induction on the evaluation and uses the
judgment at every expression that the evaluation of a guarded expression
reaches; its universal and instance cases use these four clauses.

The judgment is monotone in $N$ and $M$ (\isn{sri\_gd\_mono}), and numerals
are guarded (\isn{sri\_gd\_num}).  Its substitution theorem
(\isn{sri\_gd\_subst}) says that a guarded expression with $M \subseteq N$
stays guarded under a substitution that sends each variable of $N$ to a
variable of the new $N'$, marked if the old one was, or to a numeral, below
$\beta$ if the variable was marked, and every other variable to an
expression guarded with no variable sets.  Its two instances are the ones
the evaluation performs: the $\beta$-instance of a guarded body at a guarded
argument is guarded (\isn{sri\_gd\_bsub}), and the instance of a universal's
body at a numeral is guarded (\isn{sri\_gd\_inst}).

\begin{thm}[Tables without self-mention; classical]
\label{thm:app-rimp:tab-lv}
An expression all of whose extension constants have rank below $r_0$ is
guarded for $r_0$ at every slot level and all variable sets
(\isn{sri\_gd\_ok}), at every order package.  Hence data that meet
conditions (1) to~(3) and the
condition \isn{ante\_lv}, that if every extension constant in the slots
$\vec t$ has rank below $\mathrm{lv}(k)$ then so does every extension
constant in $\rmA{k}{\vec t}$, are a table at every package of
\isn{sri\_ord} (the first premise of the printed statements).  A \emph{table
without
self-mention} is a table that meets \isn{ante\_lv} (the locale
\isn{sri\_tab\_lv}), and the same premises give one.  So a table without
self-mention at one package of \isn{sri\_ord} is one at every such
package.
\isastmt{sri-tab-scanI}
\isastmt{sri-tab-lv-def}
\isastmt{sri-tab-lv-axioms-def}
\isastmt{sri-tab-lvI}
\thmnames{\isn{sri\_gd\_ok}, \isn{sri\_tab\_scanI}, \isn{sri\_tab\_lvI}}{The first two facts are also in the companion paper~\cite[lemma ``Two facts about the scan''; proposition ``The obligation for a table without self-mention'']{siga-paper}.}
\end{thm}

\noindent
This is \cref{thm:sri-tab-lv}.

\paragraph{Proof.}  \isn{sri\_gd\_ok} is an induction on the expression: a
variable by clause~(1), a node by clause~(2), whose side condition is the
hypothesis.  For \isn{sri\_tab\_scanI}, fix $k \in E$ and $\vec n$ of length
$\mathrm{ar}(k)$.  Numerals are well formed in \rga's signature and so
contain no extension constant (\isn{sri\_ok\_wftI}), so \isn{ante\_lv} at the
slots $\num{\vec n}$ gives that every extension constant of
$\rmA{k}{\num{\vec n}}$ has rank below $\mathrm{lv}(k)$, and
\isn{sri\_gd\_ok} gives condition~(4) at every slot level, and the same
fact about $\rmA{k}{\num{\vec n}}$ is the third alternative of condition~(5).
\isn{sri\_tab\_lvI} adds \isn{ante\_lv} itself.\qed

\noindent
In a table without self-mention the antecedent at numeral slots mentions
only constants of lower rank (\isn{sri\_ante\_lv\_num}).  The host over such
a table, at a valued package, is the locale \isn{sri\_host\_lv}; the
introduction
\isn{sri\_host\_scanI} gives a host from the premises of
\isn{sri\_tab\_scanI} and the two
conditions on the extra step.

\begin{defi}[The host]
\label{defi:app-rimp:host}
The locale \isn{sri\_host} adds to a table an \emph{extra step} $X$, a
relation between proof lists and judgments that is monotone in the proof list
(\isn{X\_mono}) and preserves $\rmW$ (\isn{X\_wff}), and a function
\isn{bnd} that gives, for each constant and slot list, a list of formulas,
the \emph{side premises} of the introduction rule; no assumption of the
locale mentions \isn{bnd}.  The locale \isn{sri\_host0} is \isn{sri\_host} at
the function $(\lambda\_\ \_.\ [\,])$ whose value is the empty list
everywhere.  It is the host of this paper, and its step relation
\isn{sri\_derives}~$P~\Gamma~c$ is the disjunction of six relations
(\isn{sri\_derives\_def0}):
\begin{enumerate}
\item \rga's step relation \isn{derives} unchanged;
\item the twelve \emph{rows} \isn{sri\_wrows}: the rules of \rga whose side
  conditions mention well-formedness or the head step, restated at $\rmW$ and
  $\rmhs$ (\isn{rkw\_sub1}, \isn{rkw\_hyp}, \isn{rkw\_negE},
  \isn{rkw\_disjI1}, \isn{rkw\_disjI2}, \isn{rkw\_eq\_subs},
  \isn{rkw\_bot\_TE}, \isn{rkw\_conv}, \isn{rkw\_convE}, \isn{rkw\_conv\_eq},
  \isn{rkw\_conv\_negE}, \isn{rkw\_R\_suc});
\item number induction at every body satisfying $\rmW$ (\isn{sri\_nind});
\item the introduction rule \isn{sri\_I} (rule \isn{sri\_II}): if $k \in E$,
  the slot list $\vec t$ has length $\mathrm{ar}(k)$,
  $\rmW(\rmF{k}{\vec t}{b})$, $P$ contains $\Gamma
  \vdash t\,\jnat$ for every slot $t$, and $P$ contains $\rmA{k}{\vec t},
  \Gamma \vdash b$, then $\Gamma \vdash \rmF{k}{\vec t}{b}$;
\item the elimination rule \isn{sri\_E} (rule \isn{sri\_EI}): if $k \in E$,
  $\vec t$ has length $\mathrm{ar}(k)$, $\rmW(\rmF{k}{\vec t}{b})$, and $P$
  contains $\Gamma \vdash
  \rmF{k}{\vec t}{b}$ and $\Gamma \vdash \rmA{k}{\vec t}$, then $\Gamma \vdash
  b$;
\item the extra step $X$.
\end{enumerate}
In \isn{sri\_host} the fourth relation is the form \isn{sri\_IB}~\isn{bnd} of
the introduction rule (rule \isn{sri\_IBI}), which has the further premise
that $P$ contains $\Gamma \vdash \varphi$ for every $\varphi$ in the list
$\isn{bnd}~k~\vec t$; at the empty list it is \isn{sri\_I}
(\isn{sri\_I\_IB}).  Other functions \isn{bnd} are used elsewhere in the
formal development, for restricted variants of the rule; this paper uses only
the empty one.  The step relation and the evaluation, level table and
soundness invariant defined over it are constants of \isn{sri\_host} that
take \isn{bnd} as an argument, after the extra step.  A printed statement that spells them out therefore shows the
term $(\lambda\_\ \_.\ [\,])$ in that position, and a locale form of a fact
that holds at every \isn{bnd} shows the variable \isn{bnd}.  Since no
assumption mentions \isn{bnd}, the two locale predicates are the same:
\isastmt{sri-host0-def}
The instances of the paper have no extra step: $X = \isn{sri\_noX}$, the empty
relation.  The locale \isn{sri\_hostv}, the \emph{valued host}, is
\isn{sri\_host} at a valued package (\cref{defi:app-rimp:ord}), and
\isn{sri\_hostv0} is \isn{sri\_hostv} at the empty list.  The elimination
rule, the evaluation, its clause and level-up are stated in \isn{sri\_host},
and level-down in \isn{sri\_hostv}; these hold at every \isn{bnd}, and
``in \isn{sri\_host}'' and ``in \isn{sri\_hostv}'' below say so.  The
introduction rule \isn{sri\_ir\_I}, completeness and the congruence of the
antecedent along slot values are stated in \isn{sri\_host0}, and soundness
over \isn{sri\_hostv0}.  Neither rule has a decidedness premise; the introduction rule is
\emph{strict} in that every slot must be derivably a number.  The premise
$\rmW(\rmF{k}{\vec t}{b})$ of the two rules is their \emph{language guard}:
the two rules speak only about rule-implications of the table's language.
\thmnames{\isn{sri\_host}, \isn{sri\_derives}}{This is the locale of the companion paper's definition, whose extra step is the fixed-point rule unless it says otherwise and whose name for the side premises is the bound list~\cite[definition ``Host'']{siga-paper}.}
\end{defi}

\noindent
In \isn{sri\_host0}, the language guard changes no valid proof list; this is
a classical fact.  Let \isn{sri\_derivesU} be the host's step relation with
the two rules restated without the language guard (\isn{sri\_Iu},
\isn{sri\_Eu}).  A proof list is valid for \isn{sri\_derivesU}
exactly when it is valid for the host's (\isn{sri\_validU\_iff}), because
every conclusion in a valid list satisfies $\rmW$ (\isn{sri\_valid\_wff}),
so the guard holds wherever a rule is applied in a valid list.  Hence a list
is a proof of a judgment for one step relation exactly when it is one for the
other, and the two have the same entailment
(\isn{sri\_provesU\_iff}, \isn{sri\_entailsU\_iff}).  The statement is about
valid lists; it does not identify the two step relations at an arbitrary
proof list.

The host's proof lists are valid lists for this step relation (the
sublocale \isn{kS} of \isn{prf\_derives\_mono}), and its entailment
$\Gamma \vdash c$ is the existence of a valid list containing the judgment.
Every derivable conclusion satisfies $\rmW$ (\isn{sri\_ent\_wff}, from the
six disjuncts' well-formedness lemmas by induction on the list).  \rga's 42
rules hold for $\vdash$ at the extended signature (\isn{sri\_s\_sub1}
\ldots{} \isn{sri\_s\_not\_allE}, generated; each is one step of the matching
disjunct appended to a valid list containing its premises, by \isn{sri\_ent1},
\isn{sri\_ent2} or \isn{sri\_ent3}).  So the entailment is a calculus over the
extended signature (\isn{sri\_is\_gcalc\_sig}) with number induction at every
body of that signature (\isn{sri\_s\_nat\_ind\_sig}), and \rga's derivations
embed (\isn{sri\_embed}, by \isn{sri\_valid\_rga}: a valid \rga list is a valid
host list).

\begin{thm}[The two rules; classical]
\label{thm:app-rimp:rules}
At the entailment level, the introduction rule in \isn{sri\_host0} and the
elimination rule in \isn{sri\_host}:
\isastmt{sri-ir-I}
\isastmt{sri-ir-E}
\thmnames{\isn{sri\_ir\_I}, \isn{sri\_ir\_E}}{}
\end{thm}

\paragraph{Proof.}
\begin{enumerate}
\item \emph{Introduction.}  The premises are the judgment
  $\rmA{k}{\vec t}, \Gamma \vdash b$ and the judgments $\Gamma \vdash
  t\,\jnat$ for the slots, a finite list of entailed judgments.  By
  \isn{sri\_valid\_all} (induction on that list, concatenating valid lists by
  \isn{kS.valid\_appendI}) one valid list $P$ contains all of them.  The
  language guard holds: the body and the slots satisfy $\rmW$ because the
  premises are entailed (\isn{sri\_ent\_wff}), so $\rmW(\rmF{k}{\vec t}{b})$
  by \isn{wftx\_rk\_F} and \isn{wftx\_rk\_c} (as $k \in E$).  The
  rule \isn{sri\_II} at $P$ gives one more step, and \isn{entails\_derivesI}
  prepends it.
\item \emph{Elimination.}  \isn{sri\_ent2} combines the two premises' lists
  and appends one \isn{sri\_EI} step, whose language guard is
  \isn{sri\_ent\_wff} at the first premise.\qed
\end{enumerate}

\begin{lem}[The antecedent respects derived equations between slots; classical]
\label{lem:app-rimp:ante-eq}
In \isn{sri\_host}: if $k \in E$, $\vec s$ has length $\mathrm{ar}(k)$,
$\Gamma \vdash s_i = t_i$ for every $i$, and $\Gamma \vdash \rmA{k}{\vec
s}$, then $\Gamma \vdash \rmA{k}{\vec t}$.
\thmnames{\isn{sri\_ante\_eq}}{}
\end{lem}

\paragraph{Proof.}
\begin{enumerate}
\item \emph{One slot} (\isn{sri\_ante\_eq1}).  Let the slot list be
  $\vec p \mathbin{+\!\!+} [s] \mathbin{+\!\!+} \vec q$ with $\vec p, \vec q$
  well formed, and let $v$ be a variable fresh for $\vec p$ and $\vec q$.  Put
  $\varphi \ldef \rmA{k}{\vec p \mathbin{+\!\!+} [v] \mathbin{+\!\!+} \vec
  q}$.  By condition~(2) of the table at the single substitution $[v :=
  x]$, and freshness, $\varphi[v := x] = \rmA{k}{\vec p \mathbin{+\!\!+} [x]
  \mathbin{+\!\!+} \vec q}$ for every $x$; by condition~(3), $\rmW(\varphi)$.
  The host's equality substitution \isn{kS.ir\_eq\_subs} at $\varphi$ moves
  the derivation from $s$ to $t$.
\item \emph{All slots} (\isn{sri\_ante\_eq\_gen}).  Induction on the list of
  equations, generalizing the prefix: the motive is ``for every prefix $\vec
  p$ of well-formed expressions with $|\vec p| + |\vec s| = \mathrm{ar}(k)$,
  $\Gamma \vdash \rmA{k}{\vec p \mathbin{+\!\!+} \vec s}$ implies $\Gamma
  \vdash \rmA{k}{\vec p \mathbin{+\!\!+} \vec t}$''.  The step replaces the
  first slot of $\vec s$ by step~1 and moves it into the prefix; the
  well-formedness of the remaining slots comes from the equations'
  well-formedness (\isn{kS.g\_wff}).  The theorem is the case of the empty
  prefix.\qed
\end{enumerate}

\subsection{The extended certificate evaluation}
\label{sec:app-rimp:eval}

\paragraph{Informally.}  The clause one would like for a full
rule-implication, ``true when the certificate exists and, if the antecedent
is true, the body is true'', mentions the relation being defined in the
hypothesis of an implication.  A clause of that shape is not monotone in the
relation, and Isabelle's inductive package, like the Knaster--Tarski
construction behind it, accepts only monotone clauses.  The clause
\isn{rko\_riT} below therefore reads the antecedent's truth from the level
parameter $L$, which is fixed for the whole inductive definition; the
relation itself occurs only at the body, positively, so the pair
\isn{rkh}/\isn{rko} is a monotone inductive definition at every $L$ and
every admitted set.  The levels then fix $L$ from below
(\cref{defi:app-rimp:levels}).  A \emph{level} is a pair $(r, \beta)$ of a
rank and a slot level, ordered with the rank first; truth at a level is the
evaluation whose parameter records the truths at the levels below it, so
an antecedent is read at its own level, which at the numeral order is at
most the level of
the node at hand (\isn{sri\_lev\_le\_num}) and whose truths are determined
by the levels below it.  The
table condition does not enter the definition.  It enters the proofs
once, in level-down (\cref{thm:app-rimp:levels}), used by the elimination
case of soundness.  The condition of tables without self-mention is used
in one more place, the renaming into the universal table
(Appendix~\ref{sec:app-rimp:univ}).  Only the antecedent is stratified; the
body of a rule-implication may contain constants of any rank.  The
informal account in the main text, with a display of the construction at a
table without self-mention, is at the
start of \cref{sec:rimp:eval}.

\begin{defi}[The evaluation]
\label{defi:app-rimp:eval}
In \isn{sri\_host}, for a \emph{level parameter} $L$ (a predicate on a rank
and an expression) and a set $K$ of \emph{admitted} constants (a predicate
on codes), the evaluation is a pair of mutually inductive relations with a
step index $s$: the head judgment $t \rmH{L,K}{s} w$ (\isn{rkh}), where $w$
is a head shape, and the value judgment $t \rmV{L,K}{s} r$ (\isn{rko}), where
$r$ is a number.  A head shape is one of \rga's (\isn{rkhR}: a $\lambda$
with its body, the recursor with zero, one or two arguments, the universal
quantifier) or an extension constant with its collected slots
(\isn{rkhI}~$k~\vec t$).  The clauses are those of \rga's witnessed
evaluation pair at the extended signature (\isn{RGA\_GSem}'s
\isn{gwhev}/\isn{gwosr}; the RGA paper~\cite{rga-paper} transcribes the
pair in its appendix ``Soundness in Detail'', under ``The Witnessed
Evaluation Pair''), with three new clauses:
\begin{enumerate}
\item \isn{rkh\_I}: if $k \in E$ and $K(k)$, then $\rmc{k} \rmH{L,K}{s+1}
  \isn{rkhI}~k~[\,]$;
\item \isn{rkh\_Iapp}: if $t \rmH{L,K}{s} \isn{rkhI}~k~\vec t$ and $|\vec t|
  < \mathrm{ar}(k)$, then $t \cdot u \rmH{L,K}{s+1} \isn{rkhI}~k~(\vec t
  \mathbin{+\!\!+} [u])$;
\item \isn{rko\_riT}, the only value clause for a full rule-implication, and it gives
  only the value $1$: if $t \rmH{L,K}{s} \isn{rkhI}~k~\vec t$ with $|\vec t|
  = \mathrm{ar}(k)$, and a list $\vec n$ of length $\mathrm{ar}(k)$ has
  $t_i \rmV{L,K}{s} n_i$ for every $i$, and $P : \{\rmA{k}{\num{\vec n}}\}
  \vdash b$ with $\quo{P} \le s$ (the \emph{certificate}), and if
  $L(\mathrm{lv}(k), \rmA{k}{\num{\vec n}})$ holds then $b \rmV{L,K}{s'} 1$ for
  some $s'$ (the \emph{semantic half}), then $t \cdot b \rmV{L,K}{s+1} 1$.
\end{enumerate}
The universal clauses carry semantic witnesses beside the certificates, as
in \rga's witnessed pair: \isn{rko\_allT} asks for a certificate $P :
\{v_0\,\jnat\} \vdash (\uparrow\! u)\cdot v_0$ with $\quo{P} \le s$ and for
$u \cdot \num{n} \rmV{L,K}{s_n} 1$ at every $n$; \isn{rko\_allF} asks for a
certificate $P : \emptyset \vdash \neg(u \cdot \num{i})$ and for $u \cdot
\num{i} \rmV{L,K}{s_i} 0$.  Certificates are host proof lists.
\thmnames{\isn{rkh}, \isn{rko}}{This is the companion paper's definition~\cite[definition ``The certificate evaluation'']{siga-paper}.}
\end{defi}

\noindent
The basic facts are ported: nothing evaluates in zero steps; both judgments
are monotone in $s$ (\isn{rko\_mono}, \isn{rkh\_mono}; the witness premises do
not mention $s$); numerals evaluate to themselves (\isn{rko\_numI},
\isn{rko\_num\_inv}); a constant alone has no value (\isn{rko\_c}); a head
\isn{rkhI}~$k~\vec t$ has $k \in E$, $K(k)$ and $|\vec t| \le
\mathrm{ar}(k)$ (\isn{rkh\_kI}, one mutual induction); the head of a
constant's spine is the constant with that spine's arguments
(\isn{rkh\_spine\_c\_inv}, induction on the spine from the right).

\begin{lem}[The evaluation is deterministic; classical]
\label{lem:app-rimp:det}
For all $L$ and $K$: a head judgment determines its head shape and excludes
every value, and a value judgment determines its value and excludes every
head shape.
\thmnames{\isn{rkh\_det\_excl}, \isn{rko\_unique\_excl}}{}
\end{lem}

\paragraph{Proof.}  One mutual induction on the evaluation, with the motive
``$t \rmH{L,K}{s} w$ implies ($t \rmH{L,K}{s'} w'$ implies $w' = w$, for all
$s', w'$) and ($t$ has no value at any index)'' for heads and ``$t
\rmV{L,K}{s} r$ implies ($t \rmV{L,K}{s'} r'$ implies $r' = r$) and ($t$ has
no head shape)'' for values.  Each case inverts the other judgment at the
same expression (\isn{rkh\_app\_inv}, \isn{rko\_app\_inv}, the vacuity lemmas)
and uses the induction hypotheses.  The new cases:
\begin{enumerate}
\item \isn{rkh\_I}: the constant's only head is \isn{rkhI}~$k~[\,]$ and it
  has no value (\isn{rkh\_c\_inv}, \isn{rko\_c}).
\item \isn{rkh\_Iapp}: by the hypothesis at $t$, every head of $t$ is
  \isn{rkhI}~$k~\vec t$, so the only clause that gives $t \cdot u$ a head is
  \isn{rkh\_Iapp} with the same slots, and the only clause that could give it
  a value is \isn{rko\_riT}, whose premise is $|\vec t| = \mathrm{ar}(k)$, against
  $|\vec t| < \mathrm{ar}(k)$.
\item \isn{rko\_riT}: symmetrically, the only clause with a value is
  \isn{rko\_riT} itself, whose value is $1$, and \isn{rkh\_Iapp} is excluded
  by $|\vec t| = \mathrm{ar}(k)$.
\end{enumerate}
The collision of \isn{rko\_allT} and \isn{rko\_allF} at one universal closes
semantically, as in \rga's witnessed pair: the true clause carries the truth
of every instance, the false clause the falsity of one, and the induction
hypothesis at that instance gives $1 = 0$.  No consistency of the host is
used.\qed

\begin{defi}[The levels and the top evaluation]
\label{defi:app-rimp:levels}
A \emph{node} of rank $r$ \emph{producing} $\psi$ is a constant $k \in E$
with $\mathrm{lv}(k) = r$ and a list $\vec n$ of length $\mathrm{ar}(k)$
with $\rmA{k}{\num{\vec n}} = \psi$ (\isn{sri\_node}~$r~\psi~k~\vec n$).
Let \isn{sri\_slots}~$r~\psi$ be the set of the slot levels of these nodes,
and \isn{sri\_mins}~$r~\psi$ the set of its $\prec_r$-minimal members, the
slot levels below which the set has no member.
The \emph{level of $\psi$ at the rank $r$} is the least number in
\isn{sri\_mins}~$r~\psi$; if that set is empty, the least number in
\isn{sri\_slots}~$r~\psi$; and $0$ if no node of rank $r$ produces $\psi$.
At the numeral order it is the least slot level of a node of rank $r$
producing $\psi$, and $0$ if there is none (\isn{sri\_lev\_num}):
\isastmt{sri-slots-def}
\isastmt{sri-mins-def}
\isastmt{sri-lev-def}
\isastmt{sri-lev-num}
\noindent
The levels are the pairs of numbers under the order \isn{sri\_lex}, the rank
first: $(r_1, a)$ is below $(r_2, b)$ when $r_1 < r_2$, or $r_1 = r_2$, $a
\prec_{r_1} b$ and $b$ lies in the accessible part \isn{sri\_accs}~$r_1$ of
$\prec_{r_1}$.  The restriction to accessible upper members makes the order
well founded at every package, with no assumption on the readings
(\isn{sri\_lex\_wf}); at the numeral order every number is accessible and the
order is the lexicographic order of pairs of numbers (\isn{sri\_lex\_num}).
\isastmt{sri-accs-def}
\isastmt{sri-ltw-def}
\isastmt{sri-lex-def}
\isastmt{sri-lex-wf}
\isastmt{sri-lex-num}
\noindent
\emph{Truth at a level}, \isn{sri\_T}, is defined by well-founded recursion
on that order; its definition goes through HOL's recursion operator, and
its content is the unfolding equation
\isastmt{sri-T-unf}
\noindent
in which $\isn{sri\_Lat}~\lambda$ is the \emph{level parameter at}
$\lambda$: at a rank $r$ and an expression $\psi$ it is
$\isn{sri\_L}~r~\psi$ when the level $(r, \isn{sri\_lev}~r~\psi)$ is below
$\lambda$, and true otherwise.  So $\psi$ is true at $\lambda = (r_0,
\beta)$ when it has the value $1$ in the evaluation that admits the
constants of rank at most $r_0$ and reads antecedents below $\lambda$ at
their own levels.  The \emph{level table} is
\isastmt{sri-L-def}
\noindent
and the \emph{top evaluation} \isn{rkT} is the value judgment at $L =
\isn{sri\_L}$ with every constant admitted; write $t \rmV{\top}{s} r$.
\thmnames{\isn{sri\_lev}, \isn{sri\_T}, \isn{sri\_L}, \isn{rkT}}{}
\end{defi}

\noindent
Three points of the definition matter later.  An antecedent that is not
below $\lambda$ is read as true, not as false; since the evaluation is
antitone in its level parameter (\cref{thm:app-rimp:levels}), this is the
choice that makes truth at a level a truth at the top.  The level of $\psi$
takes a minimal slot level among the nodes producing $\psi$, because one
expression can be the antecedent of several nodes of a rank; level-down
uses that no accessible slot level of a node producing an antecedent is
below the antecedent's level (\isn{sri\_lev\_le}, from \isn{sri\_lev\_min}),
which at the numeral order says that the level of an antecedent is at most
the slot level of every node that produces it (\isn{sri\_lev\_le\_num}); a
different choice would
not give this.  The value $0$ at an expression that no node produces is never
read, since the clause \isn{rko\_riT} consults $L$ only at antecedent
instances, and of the middle case of the
definition, which arises only when no slot level of a producing node is
minimal, the proofs use only that its value is the slot level of a
producing node.  Each level
is a least inductive evaluation with certificates; the levels supply only
the parameter $L$ that the semantic half reads.  The definition of the
evaluation does not use the table condition.  For tables without
self-mention the earlier, primitive recursive form of the level table is
kept and agrees with this one (\cref{thm:app-rimp:compat}).

\begin{thm}[The clause of the rule-implication; classical]
\label{thm:app-rimp:clause}
The clause at the rule-implication, for every $L$ and $K$, with the step index closed
existentially:
\isastmt{sri-clause-I}
\isastmt{sri-clause-E}
\thmnames{\isn{sri\_clause\_I}, \isn{sri\_clause\_E}}{Also in the companion paper~\cite[lemma ``The value clause of a rule-implication'']{siga-paper}.}
\end{thm}

\paragraph{Proof.}
\begin{enumerate}
\item \emph{Introduction.}  The spine $\rmc{k} \cdot t_1 \cdots t_m$ has
  the head \isn{rkhI}~$k~\vec t$ at index $m+1$ (\isn{rkh\_spine\_cI},
  induction on the spine from the right by \isn{rkh\_I} and \isn{rkh\_Iapp},
  using $K(k)$).  The slot values have indices $s_i$; one common bound $s_3$
  serves all of them (\isn{sri\_common\_bound}, monotonicity).  The derivation
  $\{\rmA{k}{\num{\vec n}}\} \vdash b$ has a proof list $Q$
  (\isn{kS.entails\_provesE}).  At $m' \ldef \max(m+1, s_3, \quo{Q})$, the
  clause \isn{rko\_riT} applies with the head and the slot values raised to
  $m'$ by monotonicity, the certificate $Q$, and the semantic half as given.
\item \emph{Elimination.}  Invert the value at the outer application
  (\isn{rko\_app\_inv}).  The head of the spine is \isn{rkhI}~$k~\vec t$
  (\isn{rkh\_spine\_c\_inv}), so the clause is \isn{rko\_riT}; it supplies
  the lengths, the slot values at one index, a proof list $P :
  \{\rmA{k}{\num{\vec n}}\} \vdash b$ (whose entailment form is
  \isn{kS.entails\_provesI}) and the semantic half.\qed
\end{enumerate}

\subsection{Completeness}
\label{sec:app-rimp:compl}

\begin{thm}[Completeness; classical]
\label{thm:app-rimp:complete}
In \isn{sri\_host0}, for every $L$ and $K$: if $\rmW(a)$ and $a \rmV{L,K}{s}
r$, then $\emptyset \vdash a = \num{r}$; and
\isastmt{sri-complete-open}
\thmnames{\isn{sri\_complete\_val}, \isn{sri\_complete\_open}}{Also in the companion paper~\cite[theorem ``Completeness for the evaluation''; subsection ``Completeness and the value congruence'']{siga-paper}.}
\end{thm}

\noindent
Completeness reads only certificates and values; it holds at every level
parameter and every admitted set, and it does not use the table condition
(the test theory \isn{RK\_Check2} checks that \isn{sri\_ante\_gd}, both
parts of \isn{sri\_gd\_down}, \isn{sri\_lvl\_down} and
\isn{sri\_level\_down} are absent from the cones of
\isn{sri\_complete\_open} and \isn{sri\_complete\_val}, and
that \isn{sri\_ante\_gd}, the value part of \isn{sri\_gd\_down} and
\isn{sri\_lvl\_down} are present in the cones of soundness and
consistency).  The theory \isn{RK\_Compl} is ported; this unit is a
structured sketch with the new cases in full.

\paragraph{The invariant.}  For a head shape $w$ its \emph{canonical form}
\isn{kd\_canon}~$w$ is \rga's canonical form for \rga's shapes
(\isn{rhd\_canon}) and the spine $\rmc{k} \cdot t_1 \cdots t_m$ for
\isn{rkhI}~$k~\vec t$.  The \emph{head-transfer invariant}
\isn{sri\_hok}~$t~w$ says: the canonical form of $w$ satisfies $\rmW$, and for
every list $\vec u$ of expressions satisfying $\rmW$ and every $m$, if
$\emptyset \vdash (\isn{kd\_canon}~w) \cdot \vec u = \num{m}$ then
$\emptyset \vdash t \cdot \vec u = \num{m}$.  Free variables may occur.

\paragraph{Proof.}  One mutual rule induction (\isn{sri\_complete}) with the
motive ``$t \rmH{L,K}{s} w$ implies ($\rmW(t)$ implies
\isn{sri\_hok}~$t~w$)'' for heads and ``$a \rmV{L,K}{s} r$ implies ($\rmW(a)$
implies $\emptyset \vdash a = \num{r}$)'' for values.  The induction has 24
cases, one per clause.  The new cases:
\begin{enumerate}
\item \isn{rkh\_I}: the constant is its own canonical form, so the invariant
  is trivial.
\item \isn{rkh\_Iapp}: the canonical form of \isn{rkhI}~$k~(\vec t
  \mathbin{+\!\!+} [u])$ applied to $\vec u$ is the canonical form of
  \isn{rkhI}~$k~\vec t$ applied to $u :: \vec u$ (\isn{app\_spine\_snoc}),
  so the hypothesis at $t$ with the longer argument list gives the
  invariant at $t \cdot u$.
\item \isn{rko\_riT}, worked in full.  Let $\rmW(t \cdot b)$.  By the
  hypothesis at the head, \isn{sri\_hok}~$t~(\isn{rkhI}~k~\vec t)$, so the
  slots satisfy $\rmW$; $k \in E$ by \isn{rkh\_kI}.  By the hypotheses at
  the slots, $\emptyset \vdash t_i = \num{n_i}$ for every $i$.  Let $A
  \ldef \rmA{k}{\num{\vec n}}$ and $\Delta \ldef \{\rmA{k}{\vec t}\}$.
  \begin{enumerate}
  \item $\{A\} \vdash b$, from the certificate.
  \item $\Delta \vdash t_i = \num{n_i}$ by weakening, and $\Delta \vdash
    \rmA{k}{\vec t}$ by the hypothesis rule (condition~(3) gives $\rmW$).
  \item $\Delta \vdash A$, by \cref{lem:app-rimp:ante-eq}.
  \item $A, \Delta \vdash b$ by weakening of~(a), then $\Delta \vdash b$ by
    cut with~(c).
  \item $\emptyset \vdash t_i\,\jnat$ from the slot equations
    (\isn{kS.ir\_eqD\_N1}).
  \item $\emptyset \vdash \rmF{k}{\vec t}{b}$ by \cref{thm:app-rimp:rules}
    from~(e) and~(d).
  \item $\emptyset \vdash \rmF{k}{\vec t}{b} = \num{1}$ by
    \isn{kS.ir\_true\_eqI}; the left side is the canonical form of
    \isn{rkhI}~$k~\vec t$ applied to $[b]$ (\isn{sri\_F\_canon}), so the head
    invariant gives $\emptyset \vdash t \cdot b = \num{1}$, the value's
    numeral.
  \end{enumerate}
\end{enumerate}
The 21 cases from \rga are those of \isn{RGA\_GSem}'s
\isn{gwhev\_gwosr\_complete} for the witnessed pair, at the extended
signature.  The RGA paper's appendix ``Completeness in Detail'' treats \rga's
plain evaluation, whose universal clause carries only a certificate; its cases
correspond one to one, because completeness never uses the witness premises.
The head bases (\isn{rkh\_lam}, \isn{rkh\_R}, \isn{rkh\_A}) are trivial; spine
growth (\isn{rkh\_appR1}, \isn{rkh\_appR2}) follows, as for \isn{rkh\_Iapp},
from the invariant at the longer spine (\isn{sri\_hokD} at $g :: \vec u$), with
no conversion; the $\beta$ and recursor cases
(\isn{rkh\_appLam}, \isn{rkh\_appR0}, \isn{rkh\_appRS}, \isn{rko\_appLam},
\isn{rko\_appR0}, \isn{rko\_appRS}) are closed by \isn{kS.ir\_conv\_eq} along
the matching head step and by \isn{sri\_eq\_spine\_R3}, which moves an
evaluated recursor argument to its numeral by one equality substitution at a
variable fresh for the spine; the value cases of $\mathbf 0$, successor,
equality, negation and disjunction (\isn{rko\_0I} \ldots{} \isn{rko\_orF}) by
the introduction rule of the connective and the bridge between Boolean values
and truth (\isn{kS.ir\_true\_eqI}, \isn{ir\_false\_eqI} and their converses,
\isn{sri\_num\_ne}, \isn{sri\_ne\_transport}); \isn{rko\_allT} by
\isn{kS.ir\_allI} from the certificate; \isn{rko\_allF} by
\isn{kS.ir\_not\_allI} from the certificate.  Then \isn{sri\_complete\_val} is
the value half, and \isn{sri\_complete\_open} its case $r = 1$ followed by
\isn{kS.ir\_true\_eqE}.\qed

\subsection{Substitution, head steps and value congruence (structured sketch)}
\label{sec:app-rimp:ported}

The three ported theories \isn{RK\_Subst}, \isn{RK\_HStep} and \isn{RK\_Cong}
hold for every $L$ and $K$; each is the corresponding part of
\isn{RGA\_GSem} at the extended signature with the new cases added.

\paragraph{Substitution stability} (\isn{rkh\_subf\_stable},
\isn{rko\_subf\_stable}).  Call $\sigma$ \emph{well formed} (\isn{sri\_ws}) when
every $\sigma(v)$ satisfies $\rmW$.  Then $t \rmH{L,K}{s} w$ gives $t\sigma
\rmH{L,K}{s'} w\sigma$ for some $s'$ (the shape substituted by
\isn{kdsubf}), and $t \rmV{L,K}{s} r$ gives $t\sigma \rmV{L,K}{s'} r$.  One
mutual induction (\isn{sri\_subf}) with the substitution universally
quantified in the motive.  The new case \isn{rko\_riT}: the slots of
$\sigma$-substituted spine keep their values at a common bound; the
certificate $\{A\} \vdash b$ (with $A = \rmA{k}{\num{\vec n}}$) is
substituted by \isn{kS.ir\_subf} to $\{A\sigma\} \vdash b\sigma$, and $A\sigma
= A$ because the antecedent at numerals is closed under substitution
(\isn{sri\_ante\_closed\_num}); the semantic half is the induction hypothesis
under the implication.  Lifting is a substitution, so values survive lifts
(\isn{rko\_lift\_stable}).

\paragraph{Head steps} (\isn{sri\_hstep\_sim}, \isn{sri\_hstep\_rev}).  If $c
\rmhs c'$, a value or head of $c'$ is one of $c$, and conversely; both by
induction on the head step.  The reverse direction is by inversion of the
redex's evaluation (\isn{rko\_app\_inv}, \isn{rkh\_app\_inv}, with the shape
inversions \isn{rkh\_lam\_inv}, \isn{rkh\_Rgh\_inv}, \isn{rko\_suc\_inv},
\isn{rko\_num\_inv}): a redex has exactly one applicable clause, whose
premise is the reduct's evaluation.  The new parts: a spine headed by an extension constant has no
head step (\isn{sri\_spine\_no\_hstep}, induction on the head step;
\isn{sri\_F\_no\_hstep}), and in the spine case the inversion of
$t \cdot u$ gains the alternatives \isn{rkh\_Iapp} and \isn{rko\_riT}, each
moved along the step of the function part by the induction hypothesis at the
head \isn{rkhI}.  The head step commutes with well-formed substitutions
(\isn{sri\_hstepx\_subf}).

\paragraph{Value congruence.}  The relation \isn{sri\_vcrd}~$L~K~d$ relates two
expressions under $d$ binders when they share a skeleton up to replacing
well-formed subexpressions by well-formed subexpressions with the same value:
a site is the $d$-fold lift of a pair $X, Y$ with $\rmW(X)$, $\rmW(Y)$, $X
\rmV{L,K}{s_x} n$ and $Y \rmV{L,K}{s_y} n$ (\isn{sri\_vcrd\_val}); variables
and operators relate componentwise.  Its judgment-level case is
\isn{sri\_vcr}, at $d = 0$.  Two facts carry the soundness proof.
\begin{enumerate}
\item \emph{Simulation} (\isn{rkh\_vcr}, \isn{rko\_vcr}): a value is kept,
  and a head shape is kept up to related components (\isn{sri\_hrel}), along
  any related expression; one mutual induction.  The new case \isn{rko\_riT}:
  by the hypothesis at the head, the related function part has a head
  \isn{rkhI}~$k~\vec t'$ with $\vec t'$ related slotwise to $\vec t$
  (\isn{sri\_hrel\_IE}); the slots keep their values $\vec n$; the antecedent
  at the numerals $\rmA{k}{\num{\vec n}}$ is unchanged; the certificate moves
  on the body only, from $\{A\} \vdash b$ to $\{A\} \vdash b'$ by the
  proof-level transport (\isn{sri\_vcr\_transport}); the semantic half moves
  by the hypothesis at the body.  A site at the whole application closes by
  uniqueness of values.
\item \emph{Transport} (\isn{sri\_vcr\_transport}): if $A$ and $B$ are related
  and $\Gamma \vdash A$, then $\Gamma \vdash B$.  The relation is the
  reflexive-transitive closure of single-site replacements
  (\isn{sri\_vcr\_imp\_vcrs\_star}); a single site is extracted at a fresh
  variable (\isn{sri\_vcrsd\_extract}), the two site expressions are equal to
  the common numeral by completeness (\cref{thm:app-rimp:complete}), and one
  equality substitution of the host moves the derivation
  (\isn{sri\_vcrs\_transport}).  The certificates are moved by derivations,
  which is why a Leibniz law for values goes through this transport.
\end{enumerate}

\begin{lem}[The antecedent's truth depends on the values of the slots; classical]
\label{lem:app-rimp:cong-ante}
In \isn{sri\_host0}, for every $L$ and $K$: if $k \in E$, $|\vec t| = |\vec
n| = \mathrm{ar}(k)$, every slot satisfies $\rmW$, and $t_i \rmV{L,K}{s_i}
n_i$ for every $i$, then $\rmA{k}{\vec t}$ has the value $1$ exactly when
$\rmA{k}{\num{\vec n}}$ has the value $1$.
\thmnames{\isn{sri\_cong\_ante}}{Also in the companion paper, which writes the facts of this subsection in full~\cite[corollary ``Congruence of antecedents''; subsection ``Completeness and the value congruence'']{siga-paper}.}
\end{lem}

\paragraph{Proof.}
\begin{enumerate}
\item Each slot and its numeral are related: a valued swap of two well-formed
  expressions with the same value (\isn{sri\_vcr\_swap}, with \isn{rko\_numI});
  likewise in the other direction.
\item \emph{The antecedents are related} (\isn{sri\_cong\_ante\_gen}).  Let
  $\vec v \ldef [v_0, \dots, v_{m-1}]$ for $m = \mathrm{ar}(k)$, and let
  $\sigma$, $\sigma'$ send $v_i$ to $t_i$ and to $\num{n_i}$ and fix the other
  variables.  By condition~(2) of the table, $\rmA{k}{\vec v}\sigma =
  \rmA{k}{\vec t}$ and $\rmA{k}{\vec v}\sigma' = \rmA{k}{\num{\vec n}}$.
  Pointwise related substitutions give related images (\isn{sri\_vcr\_subf1}).
\item The simulation (\isn{rko\_vcr\_ex}) in both directions.\qed
\end{enumerate}

\subsection{Levels}
\label{sec:app-rimp:levels}

\begin{thm}[Level-up, level-down, and the level table at the top; classical]
\label{thm:app-rimp:levels}
Part~(i) holds in \isn{sri\_host}, and parts (ii) and~(iii) in the valued
host \isn{sri\_hostv}; ``below'' is meant in the package's order, which at
the numeral order is $<$.
(i) \emph{level-up} (\isn{sri\_T\_up}, \isn{sri\_L\_up}): if $\psi$ is true
at a level $\lambda$, then $\psi \rmV{\top}{s} 1$ for some $s$; in
particular $\isn{sri\_L}~l~\varphi$ gives $\varphi \rmV{\top}{s} 1$ for some
$s$ (at $l = \mathrm{lv}(k)$ this is \isn{sri\_lvl\_up});
(ii) \emph{level-down from the guard discipline} (\isn{sri\_gd\_down}): let
$r_0$ and $\beta$ be numbers, $K$ an admitted set that contains every
constant of rank at most $r_0$, and $L_{\mathrm{low}}$,
$L_{\mathrm{top}}$ two level parameters such that
$L_{\mathrm{low}}(\mathrm{lv}(k), \rmA{k}{\num{\vec n}})$ implies
$L_{\mathrm{top}}(\mathrm{lv}(k), \rmA{k}{\num{\vec n}})$ at every node $(k,
\vec n)$ that is \emph{low}, that is, of rank below $r_0$, or of rank $r_0$,
positive arity and slot level below $\beta$ (\isn{sri\_lowN}).  If $t$ is
guarded for $r_0$ and $\beta$ with no variable sets and $t
\rmV{L_{\mathrm{top}},\top}{s} r$, where $\top$ admits every constant, then
$t \rmV{L_{\mathrm{low}},K}{s'} r$ for some $s'$; and likewise for heads,
with a head shape whose stored expressions are guarded;
(iii) (\isn{sri\_lvl\_down}) for $k \in
E$ and $|\vec n| = \mathrm{ar}(k)$, if $\rmA{k}{\num{\vec n}} \rmV{\top}{s} 1$
then $\isn{sri\_L}~(\mathrm{lv}(k))~(\rmA{k}{\num{\vec n}})$; hence
\isastmt{sri-L-iff-top}
\thmnames{\isn{sri\_T\_up}, \isn{sri\_gd\_down}, \isn{sri\_L\_iff\_top}}{The first two facts and the two directions of the third are also in the companion paper~\cite[corollary ``Level-up'', lemmas ``Guarded evaluation'' and ``Level-down'']{siga-paper}.}
\end{thm}

\noindent
The last statement is \cref{thm:sri-Ltop}.

\paragraph{Proof.}
\begin{enumerate}
\item \emph{The evaluation is antitone in the level parameter and monotone
  in the admitted set} (\isn{sri\_anti}).  If $K \subseteq K'$ and
  $L'(l, \varphi)$ implies $L(l, \varphi)$ for all $l$ and $\varphi$, every
  judgment at $(L, K)$ holds at $(L', K')$, with the same step index.
  Mutual induction with the motive ``the judgment at $(L, K)$ implies the
  same judgment at $(L', K')$''.  The only case that reads $K$ is
  \isn{rkh\_I}.  The only case that reads $L$ is \isn{rko\_riT}, where $L$
  occurs as the hypothesis of the semantic half, so a parameter that holds
  of fewer antecedents makes the semantic half's demand weaker;
  \isn{rko\_allT} is rebuilt from its hypotheses.  The
  special cases with one parameter fixed are \isn{sri\_Kmono} and, for
  parameters that agree at the ranks of admitted constants,
  \isn{sri\_Lcong}.
\item \emph{Level-up} (i).  By the unfolding equation, $\psi$ true at
  $\lambda$ is $\psi \rmV{\isn{sri\_Lat}~\lambda,\ K}{s} 1$ with $K$ the
  constants of rank at most the rank of $\lambda$.  Every constant is
  admitted at the top, and $\isn{sri\_L}~r~\varphi$ implies
  $\isn{sri\_Lat}~\lambda~r~\varphi$, since the latter is the former or
  true; step~1 gives the value at the top.  \isn{sri\_L\_up} is the case
  $\lambda = (l, \isn{sri\_lev}~l~\varphi)$.  The same step, with the
  transitivity of the order of levels at a valued package
  (\isn{sri\_lex\_trans}), gives that truth
  at a level is truth at every higher level (\isn{sri\_level\_mono}, in
  \isn{sri\_hostv}).
\item \emph{Level-down} (ii).  One mutual induction on the evaluation at
  $(L_{\mathrm{top}}, \top)$, with the motive ``if $t$ is guarded, then $t$
  has the same head shape at $(L_{\mathrm{low}}, K)$ for some step index,
  and the shape is guarded'' for heads and ``if $t$ is guarded, then $t$ has
  the same value at $(L_{\mathrm{low}}, K)$ for some step index'' for
  values.  The step index is existential because the restricted evaluation
  may take a different route through a disjunction.  A head shape is
  \emph{guarded} (\isn{sri\_gdh}) when the expressions stored in it are, and,
  for a constant with collected slots \isn{rkhI}~$k~\vec t$, when $k$ has
  rank below $r_0$, or has rank $r_0$ and positive arity with a first slot
  that is a numeral below $\beta$.  Each case first inverts the guard
  judgment at the expression (\isn{sri\_gd\_app0}, \isn{sri\_gd\_or0},
  \isn{sri\_gd\_app\_inv} and the inversions at the other constructors).  The
  cases:
  \begin{enumerate}
  \item \isn{rkh\_I}: a guarded constant alone has rank below $r_0$
    (\isn{sri\_gd\_c\_inv}), so $K$ admits it.  \isn{rkh\_Iapp}: either the
    spine is guarded componentwise and the hypothesis applies, or the
    application is a constant of rank $r_0$ at a numeral below $\beta$
    (clause~(5)), which $K$ admits and whose shape is guarded.
  \item \isn{rkh\_appLam}, \isn{rko\_appLam}: if function and argument are
    guarded, the $\lambda$ shape's body is guarded by the hypothesis, hence
    so is the $\beta$-instance (\isn{sri\_gd\_bsub}); if the application is a
    numeral instance (clause~(4)), the $\beta$-instance is guarded by
    \isn{sri\_gd\_inst}.  The hypothesis applies at the instance.
  \item The recursor cases: the recursor's stored arguments are guarded by
    the shape predicate, so the hypotheses apply at the reducts.
  \item \isn{rko\_allT}, \isn{rko\_allF}: if the universal is guarded by
    clause~(3), each instance $u \cdot \num{n}$ is guarded by clause~(4); if
    it is guarded componentwise, the instances are guarded as applications
    of a guarded expression to a numeral.  The certificate is a proof list
    and is not evaluated, so it is kept as it stands.
  \item The disjunction cases: if both disjuncts are guarded, the hypotheses
    apply.  Otherwise the left disjunct is a guard that is true outright,
    the negation of a comparison $R \cdot \num{n} \cdot \num{\beta}$ with
    $n$ not below $\beta$ (at the numeral order, $\beta \le n$)
    or of an equation between different numerals; its value is true in
    every evaluation (\isn{sri\_lt\_false\_val}, \isn{sri\_neq\_val}) and
    never false (\isn{sri\_lt\_not\_false}, \isn{sri\_neq\_not\_false}).
    This is where the valued package is used: the comparison has the
    truth value of $n \prec \beta$ in \rga's witnessed evaluation by
    assumption, a value in \rga's witnessed evaluation is a value in the
    host's evaluation at every level parameter and admitted set
    (\isn{sri\_rga\_value}, by rule induction on \rga's evaluation), and so
    the comparison has that value in the host (\isn{sri\_R\_val\_host}).  So
    the disjunction's value is true and the restricted evaluation obtains it
    from the left disjunct, without evaluating the right one.
  \item \isn{rko\_riT}: the head \isn{rkhI}~$k~\vec t$ has the same shape at
    $(L_{\mathrm{low}}, K)$ and that shape is guarded, so the slots are
    guarded and their values move down, to one common step index
    (\isn{sri\_common\_step}).  The node $(k, \vec n)$ is low: either $k$ has
    rank below $r_0$, or its first slot is a numeral below $\beta$, which is
    the head of $\vec n$.  The body is guarded as a component, so its truth
    moves down under the implication of the semantic half, whose hypothesis
    moves up by the assumption on the two parameters at low nodes.  The
    certificate does not change.
  \end{enumerate}
\item \isn{sri\_lvl\_down} (iii), at the numeral order.  Let $\psi = \rmA{k}{\num{\vec n}}$, $r =
  \mathrm{lv}(k)$ and $\beta = \isn{sri\_lev}~r~\psi$.  Some node $(k_0, \vec
  n_0)$ of rank $r$ produces $\psi$ with slot level exactly $\beta$
  (\isn{sri\_lev\_ex}); the table condition at that node
  (\isn{sri\_ante\_gd}), not at $(k, \vec n)$, says that $\psi$ is guarded
  for $r$ and $\beta$.  Apply (ii) with $L_{\mathrm{top}} = \isn{sri\_L}$,
  $L_{\mathrm{low}} = \isn{sri\_Lat}~(r, \beta)$ and $K$ the constants of
  rank at most $r$.  Its assumption holds: at a low node $(k', \vec n')$
  with antecedent $A$, the level of $A$ at the rank of $k'$ is at most the
  slot level of the node (\isn{sri\_lev\_le\_num}), so the level of $A$ is below
  $(r, \beta)$ and $\isn{sri\_Lat}~(r, \beta)$ is \isn{sri\_L} there.  The
  conclusion is that $\psi$ is true at $(r, \beta)$, by the unfolding
  equation, which is $\isn{sri\_L}~r~\psi$.  \isn{sri\_L\_iff\_top} is (i)
  and (iii).\qed
\end{enumerate}

\noindent
Step~4 is where the least slot level is used: with another choice among
the nodes producing an antecedent, the proof's bound \isn{sri\_lev\_le\_num} at the
low nodes would not hold.

\paragraph{Step~4 at a general valued package.}  The mechanized proof of
\isn{sri\_lvl\_down} is for every valued package, where the reading
$\prec_r$ need not be well founded, and it has one more argument; this
paper uses the theorem at the numeral order only.  The proof first shows
that either $\psi$ contains only constants of rank below $r$, or the
level $\beta$ lies in the accessible part of $\prec_r$.  If the constant $k_0$
has no slot, then $\beta = 0$, which is accessible since no number is
$\prec_r 0$ (\isn{sri\_accs\_zero}).  Otherwise the accessibility condition
(condition~(5) of \cref{defi:app-rimp:tab}) at $k_0$ gives three cases.  If
$\prec_r$ is well founded, every number is accessible.  If the antecedent of
$k_0$ begins with the accessibility conjunct at the level slot, then,
since $\psi$ is true at the top, the conjunct $\isn{sri\_acc}~(R_r) \cdot
\num{\beta}$ is true, and a true evaluation of the accessibility expression
at a numeral gives the accessibility of the number in HOL
(\isn{sri\_acc\_conj}, from \isn{sri\_acc\_true}, a rule induction on the
evaluation that uses the comparison's values).  If the antecedent of $k_0$
at numeral slots contains only constants of rank below $r$, so does $\psi$.
In the case of lower-ranked constants only, the level-down of tables without
self-mention applies (\isn{sri\_level\_down}, below).  In the case of an
accessible $\beta$ the proof is step~4 with a different order argument at a
low node $(k', \vec n')$ of rank $r$: its slot level $\beta'$ is $\prec_r
\beta$, hence accessible, since the accessible part is closed downward; so
the level $\ell'$ of its antecedent is minimal among the slot levels of the
nodes producing that antecedent (\isn{sri\_lev\_min}), and $\beta'$ is not
$\prec_r \ell'$; by negative transitivity, $\ell' \prec_r \beta$, and since
$\beta$ is accessible the level $(r, \ell')$ is below $(r, \beta)$.
\isastmt{sri-rga-value}
\isastmt{sri-R-val-host}
\isastmt{sri-acc-true}
\isastmt{sri-acc-conj}
\isastmt{sri-lev-min}

\noindent
An expression all of whose constants have rank below $l$
is guarded for $l$ at the slot level $0$, where no node of rank $l$ is low,
so (ii) also gives the level-down of tables without self-mention in its
earlier form: if every extension constant of $\varphi$ has rank below $l$
and $\varphi \rmV{\top}{s} 1$, then $\isn{sri\_L}~l~\varphi$
(\isn{sri\_level\_down}; that no node of rank $l$ is low at the slot level
$0$ is the assumption that no number is below $0$).

\begin{thm}[Without self-mention the level table is the primitive recursive one; classical]
\label{thm:app-rimp:compat}
By primitive recursion on $l$, let $\isn{sri\_TfO}~0$ be everywhere false and
$\isn{sri\_TfO}~(l+1)$ be $\isn{sri\_TfO}~l$ updated at the rank $l$ to the
predicate ``$\varphi \rmV{\isn{sri\_TfO}~l,\ K_l}{s} 1$ for some $s$'', where
$K_l$ admits the constants of rank below $l$; let
\isastmt{sri-LO-def}
\noindent
and let \isn{rkTO} be the value judgment at $L = \isn{sri\_LO}$ with every
constant admitted.  In \isn{sri\_host\_lv}, the valued host at a table
without self-mention, at every \isn{bnd} (\cref{defi:app-rimp:host}):
\isastmtLoc{sri-LO-agree+1}
\isastmtLoc{sri-LO-top+1}
\thmnames{\isn{sri\_LO\_agree}, \isn{sri\_LO\_top}}{}
\end{thm}

\noindent
This is \cref{thm:sri-compat}.  The definitions and the level-up of this
table (\isn{sri\_L\_upO}) hold in every host; its level-down
(\isn{sri\_lvl\_downO}), by the induction \isn{sri\_down\_gen} that restricts
a top evaluation to the constants satisfying a predicate, with the shape
predicate \isn{sri\_okh}, uses \isn{ante\_lv}.

\paragraph{Proof.}  \isn{sri\_LO\_agree}, by strong induction on the rank
$\mathrm{lv}(k)$.  The antecedent $A$ at numeral slots has only constants of
rank below $\mathrm{lv}(k)$ (\isn{sri\_ante\_lv\_num}), so it is guarded for
$\mathrm{lv}(k)$ at the slot level $0$ (\isn{sri\_gd\_ok}), and the low nodes
are those of rank below $\mathrm{lv}(k)$, at which the two tables agree by
the induction hypothesis.  If $\isn{sri\_LO}~(\mathrm{lv}(k))~A$, then $A$ is
true at the top evaluation over \isn{sri\_LO} (\isn{sri\_L\_upO});
\cref{thm:app-rimp:levels}(ii) with $L_{\mathrm{top}} = \isn{sri\_LO}$,
$L_{\mathrm{low}} = \isn{sri\_L}$ and every constant admitted makes it true
at the top evaluation; and (iii) gives $\isn{sri\_L}~(\mathrm{lv}(k))~A$.
The converse is symmetric, with \isn{sri\_lvl\_downO}.  For
\isn{sri\_LO\_top}: the evaluation reads its level parameter only at
antecedent instances (\isn{sri\_anti\_inst}), where the two tables agree, so
each top evaluation's judgments are the other's.\qed

\subsection{Soundness}
\label{sec:app-rimp:sound}

\begin{defi}[The invariant]
\label{defi:app-rimp:owsjt}
For a substitution $\sigma$ and an expression $c$, $c$ is \emph{true under}
$\sigma$ (\isn{sri\_wstrue}) when $c\sigma \rmV{\top}{s} 1$ for some $s$;
$\sigma$ \emph{satisfies} $H$ (\isn{sri\_whsat}) when every member of $H$ is
true under $\sigma$.  The judgment $H \vdash c$ is \emph{valid}
(\isn{sri\_owsjt}~$H~c$) when $c$ is true under every well-formed
substitution that satisfies $H$, closing or not.  This is the open witnessed
judgment truth of \rga's soundness proof at the top evaluation.
\thmnames{\isn{sri\_owsjt}}{}
\end{defi}

\begin{defi}[The soundness locale]
\label{defi:app-rimp:sound}
The locale \isn{sri\_sound} adds to the valued host at the empty list of
side premises, \isn{sri\_hostv0} (\cref{defi:app-rimp:host}), one
assumption,
\isn{X\_sound}: a step of the extra step $X$ whose premise list is valid, and
all of whose judgments with well-formed contexts are valid, has a valid
conclusion when its context is well formed.  The invariant takes the
reading \isn{slt} as a parameter, through the level table of the top
evaluation.
\isastmt{sri-hostv-def}
\isastmt{sri-sound-def}
\isastmt{sri-sound-axioms-def}
\thmnames{\isn{sri\_sound}}{}
\end{defi}

\begin{thm}[Soundness; classical]
\label{thm:app-rimp:sound}
In \isn{sri\_sound}, every judgment of a valid host proof list whose context
is well formed is valid:
\isastmt{sri-prf-sound}
Every table at a valued package, with no extra step, gives an instance of
the locale; at the numeral order the second premise is
\isn{sri\_ordv\_num}:
\isastmt{sri-sound-noX}
\thmnames{\isn{sri\_prf\_sound}, \isn{sri\_sound\_noX}}{The first fact is also in the companion paper, whose proof has the same cases and adds the fixed-point rule's~\cite[subsection ``Soundness and consistency of the host'', ``The induction over derivations'']{siga-paper}.}
\end{thm}

\noindent
This is \cref{thm:sri-sound}.  \isn{sri\_sound\_noX} is immediate: the empty
relation is monotone, preserves well-formedness, and has no step to check.

\paragraph{Proof of \isn{sri\_prf\_sound}.}  Induction on the proof list $P$,
generalizing the judgment; the motive is ``for every $H$, $c$: if $P$ is valid,
$P$ contains $H \vdash c$ and $H$ is well formed, then \isn{sri\_owsjt}~$H~c$''.
\begin{enumerate}
\item The empty list contains nothing.
\item For $(H_0, c_0) :: P'$, the list $P'$ is valid and $(H_0, c_0)$ is one
  step from $P'$.  A judgment contained in $P'$ is valid by the hypothesis.
  Otherwise the judgment is $(H_0, c_0)$; by \isn{sri\_dx\_split} the step is
  one of four kinds.  \rga's step, the twelve rows and number induction
  embed into one auxiliary relation \isn{sri\_dx}, \rga's 42 rules restated at
  the extended signature, a device of this proof only (\isn{sri\_dx\_rga},
  \isn{sri\_dx\_wrows}, \isn{sri\_dx\_nind}); the other kinds are \isn{sri\_I},
  \isn{sri\_E} and $X$.
\item Each kind is closed by its step lemma, whose premise is the induction
  hypothesis at $P'$: \isn{sri\_dx\_step} (\cref{lem:app-rimp:dx}),
  \isn{sri\_I\_step} and \isn{sri\_E\_step} (\cref{thm:app-rimp:IE}), and
  \isn{X\_sound}.\qed
\end{enumerate}

\begin{lem}[The auxiliary steps preserve the invariant; classical; structured sketch]
\label{lem:app-rimp:dx}
In \isn{sri\_host0}: if $P'$ is valid, $(H, c)$ is an \isn{sri\_dx} step from
$P'$, every judgment of $P'$ with a well-formed context is valid, and $H$ is
well formed, then \isn{sri\_owsjt}~$H~c$.
\thmnames{\isn{sri\_dx\_step}}{}
\end{lem}

\noindent
The lemma is \isn{RGA\_GSem}'s \isn{gs\_rga\_step} at the extended signature
(generated by \isn{mk\_step.py}); it is a case analysis on the 42 rules, each
case taking an arbitrary well-formed $\sigma$ satisfying $H$.  The case of
universal introduction carries the idea of the proof and is written in full.

\paragraph{The case \isn{rkx\_allI}.}  The premise $v_0\,\jnat,\
\uparrow\! H \vdash (\uparrow\! f) \cdot v_0$ is contained in $P'$, the
conclusion is $H \vdash \mathbf A \cdot f$, and the context of the premise is
well formed.  Fix a well-formed $\sigma$ satisfying $H$.
\begin{enumerate}
\item \emph{The certificate.}  The premise is derivable (its list is $P'$).
  Substitute $\tau \ldef (v_0 \mapsto v_0;\ v_{i+1} \mapsto \uparrow\!
  \sigma(v_i))$ in it (\isn{kS.ir\_subf1}; the images are well formed by
  lifting): the image of the context is $v_0\,\jnat$ together with the
  lifted images $\uparrow\!(h\sigma)$ for $h \in H$, and the conclusion
  becomes $(\uparrow\!(f\sigma)) \cdot v_0$.
\item \emph{Discharging the hypotheses by completeness.}  Each $h \in H$ is
  true under $\sigma$, so $h\sigma \rmV{\top}{s} 1$, and $h\sigma$ is well
  formed; by \cref{thm:app-rimp:complete}, $\emptyset \vdash h\sigma$, and
  lifting a derivation (\isn{kS.ir\_lift}) gives $\emptyset \vdash
  \uparrow\!(h\sigma)$.  A cut against the finite set
  (\isn{kS.ir\_cut\_set}) leaves $\{v_0\,\jnat\} \vdash (\uparrow\!(f\sigma))
  \cdot v_0$.  Let $Q$ be a proof list of it.
\item \emph{The semantic witnesses.}  For each $n$, the substitution
  $\tau_n \ldef (v_0 \mapsto \num{n};\ v_{i+1} \mapsto \sigma(v_i))$ is well
  formed and satisfies the premise's context: $v_0\,\jnat$ becomes
  $\num{n}\,\jnat$, true since $\num{n} \rmV{\top}{n+1} n$; a lifted
  hypothesis $\uparrow\! h_0$ becomes $h_0\sigma$, true by assumption.  The
  validity of the premise (the induction hypothesis) gives
  $(f\sigma) \cdot \num{n} \rmV{\top}{s_n} 1$.
\item \emph{The value.}  $\mathbf A$ has the head \isn{rhA}, and the clause
  \isn{rko\_allT} at the index $\max(1, \quo{Q}) + 1$ with the certificate
  $Q$ and the witnesses of step~3 gives $\mathbf A \cdot (f\sigma)
  \rmV{\top}{s} 1$, that is, $\mathbf A \cdot f$ is true under $\sigma$.
\end{enumerate}
So soundness uses completeness: the certificate of a true universal is built
by substituting into the premise's derivation and discharging the substituted
hypotheses, which are true, by completeness.

\paragraph{The other cases.}  The routine cases close by the truth helpers of
\isn{RK\_Truth} and the inversion lemmas of the evaluation: \isn{rkx\_hyp},
\isn{rkx\_wk1}, \isn{rkx\_cut}, the four truth-value bridges
(\isn{rkx\_true\_eqI} \ldots{} \isn{rkx\_false\_eqE}), \isn{rkx\_negE},
\isn{rkx\_dnegI}, \isn{rkx\_dnegE}, the disjunction rules
(\isn{rkx\_disjI1} \ldots{} \isn{rkx\_disjE3}), the equality and number rules
(\isn{rkx\_eq\_refl1}, \isn{rkx\_eq\_refl2}, \isn{rkx\_eq\_sym},
\isn{rkx\_ne\_sym}, \isn{rkx\_eqTI}, \isn{rkx\_eqTE}, \isn{rkx\_0},
\isn{rkx\_suc\_ne0}, \isn{rkx\_suc\_neI}, \isn{rkx\_suc\_TI},
\isn{rkx\_suc\_eqE}, \isn{rkx\_suc\_neE}, \isn{rkx\_suc\_TE}) and
\isn{rkx\_bot\_TE} (the divergent constant has no value, \isn{rko\_bot}).  The
substitution rule \isn{rkx\_sub1} moves $\sigma$ to $\sigma[v :=
t\sigma]$ (\isn{subf\_sub1\_update}).  The remaining cases use the ported kit
of Appendix~\ref{sec:app-rimp:ported}:
\begin{enumerate}
\item \isn{rkx\_eq\_subs}: the two sides of the premise equation have one
  value under $\sigma$, so $\sigma[i := a\sigma]$ and $\sigma[i := b\sigma]$
  are pointwise related, and the value congruence moves the truth of $p$.
\item \isn{rkx\_R\_suc}: $m\sigma$ has a value $v$ and the right side a value;
  value congruence replaces $m\sigma$ by $\num{v}$ inside the right side, and
  the recursor clause \isn{rko\_appRS} at $\Sx(m\sigma)$, of value $v + 1$,
  gives the left side the same value, so the equation is true.
\item \isn{rkx\_conv}, \isn{rkx\_conv\_eq}: \isn{sri\_hstep\_sim} at the
  substituted head step; \isn{rkx\_convE}, \isn{rkx\_conv\_negE}: the reverse
  simulation \isn{sri\_hstep\_rev\_rko}, by inversion of the redex's
  evaluation.
\item \isn{rkx\_allE}: the argument $a\sigma$ has a value $v$; the true
  clause of the universal (\isn{rko\_Aapp\_inv}) carries the truth of the
  witness at $\num{v}$, and value congruence moves it from $\num{v}$ to
  $a\sigma$.
\item \isn{rkx\_not\_allI}: the refuted instance at $a\sigma$ moves to the
  numeral $\num{v}$ of its value by value congruence; its negation is true and
  well formed, so derivable by completeness, which supplies the refutation
  certificate of \isn{rko\_allF}.
\item \isn{rkx\_not\_allE}: the universal is false under $\sigma$, so its
  false clause supplies an index $i$ and $(f\sigma) \cdot \num{i}
  \rmV{\top}{s_i} 0$; the substitution $(v_0 \mapsto \num{i};\ v_{j+1} \mapsto
  \sigma(v_j))$ satisfies the extended context, and the premise's validity
  gives the conclusion.
\item \isn{rkx\_nat\_ind}: the bound $a\sigma$ has a value $v_a$; an
  induction in HOL on $m$ shows that $c$ is true under $\sigma[i :=
  \num{m}]$ for every $m$ (the base from the first premise, the step from the
  second at the substitution $\sigma[i := \num{m}]$, which satisfies
  $v_i\,\jnat$, $c$ and $H$ because $i$ is not free in $H$); at $m = v_a$
  the value congruence from $\num{v_a}$ to $a\sigma$ gives the conclusion.
\end{enumerate}

\begin{thm}[The two rules preserve the invariant; classical]
\label{thm:app-rimp:IE}
Part~(1) holds in \isn{sri\_host0} and part~(2), which uses level-down, in
the valued host \isn{sri\_hostv0}.  For $k \in E$ and $|\vec t| =
\mathrm{ar}(k)$:
\begin{enumerate}
\item if $H$ is well formed, $H \vdash t\,\jnat$ and \isn{sri\_owsjt}~$H~(t\,\jnat)$
  for every slot, $\rmA{k}{\vec t}, H \vdash b$ and
  \isn{sri\_owsjt}~$(\rmA{k}{\vec t}, H)~b$, then
  \isn{sri\_owsjt}~$H~(\rmF{k}{\vec t}{b})$;
\item if $H \vdash \rmF{k}{\vec t}{b}$, \isn{sri\_owsjt}~$H~(\rmF{k}{\vec
  t}{b})$ and \isn{sri\_owsjt}~$H~(\rmA{k}{\vec t})$, then
  \isn{sri\_owsjt}~$H~b$.
\end{enumerate}
The step forms \isn{sri\_I\_step} and \isn{sri\_E\_step} read the premises off a
valid list $P'$ with the induction hypothesis of \cref{thm:app-rimp:sound}.
\thmnames{\isn{sri\_I\_sound}, \isn{sri\_E\_sound}}{}
\end{thm}

\paragraph{Proof of (1), introduction.}  Fix a well-formed $\sigma$ satisfying
$H$; write $\vec t\sigma$ for the substituted slots.
\begin{enumerate}
\item \emph{Slot values.}  Each $t\,\jnat$ is true under $\sigma$, so each
  $t\sigma$ has a value (\isn{sri\_wstrue\_NE}); a list $\vec n$ collects them
  (\isn{sri\_slot\_vals}, by \isn{sri\_list\_choice}).  Let $A \ldef
  \rmA{k}{\num{\vec n}}$; $\rmW(A)$ by condition~(3).
\item \emph{The certificate.}  Substituting $\sigma$ in the premise
  (\isn{kS.ir\_subf}, with the context well formed by condition~(3)) gives
  $H\sigma \cup \{\rmA{k}{\vec t\sigma}\} \vdash b\sigma$, by condition~(2).
  Each member of $H\sigma$ is true and well formed, so derivable from no
  hypotheses (\cref{thm:app-rimp:complete}); a cut against the set
  (\isn{kS.ir\_cut\_set}) leaves $\{\rmA{k}{\vec t\sigma}\} \vdash b\sigma$.
  By value-completeness $\emptyset \vdash t_i\sigma = \num{n_i}$, so
  $\{A\} \vdash \num{n_i} = t_i\sigma$ by symmetry and weakening, and
  \cref{lem:app-rimp:ante-eq} from the hypothesis $\{A\} \vdash A$ gives
  $\{A\} \vdash \rmA{k}{\vec t\sigma}$.  Weakening and cut give $\{A\} \vdash
  b\sigma$.
\item \emph{The semantic half.}  Assume $\isn{sri\_L}~(\mathrm{lv}(k))~A$.
  Level-up (\isn{sri\_lvl\_up}) gives $A \rmV{\top}{s} 1$; the antecedent's
  congruence (\cref{lem:app-rimp:cong-ante}) at the slot values gives
  $\rmA{k}{\vec t\sigma} \rmV{\top}{s'} 1$, that is, $\sigma$ satisfies
  $\rmA{k}{\vec t}, H$.  The premise's validity gives $b\sigma \rmV{\top}{s''}
  1$.
\item \emph{The value.}  The clause introduction
  (\cref{thm:app-rimp:clause}) with the slot values, the certificate and the
  semantic half gives $\rmF{k}{\vec t\sigma}{b\sigma} \rmV{\top}{s} 1$, which
  is $\rmF{k}{\vec t}{b}\sigma$ (\isn{sri\_F\_subf}).\qed
\end{enumerate}

\paragraph{Proof of (2), elimination.}  Fix a well-formed $\sigma$ satisfying
$H$.
\begin{enumerate}
\item $\rmF{k}{\vec t\sigma}{b\sigma} \rmV{\top}{s_0} 1$ by the validity of
  the first premise and \isn{sri\_F\_subf}.
\item The clause elimination (\cref{thm:app-rimp:clause}) gives slot values
  $\vec n$ of $\vec t\sigma$ and the semantic half: if
  $\isn{sri\_L}~(\mathrm{lv}(k))~(\rmA{k}{\num{\vec n}})$ then $b\sigma$ is
  true.  The certificate is not used.
\item $\rmA{k}{\vec t}\sigma = \rmA{k}{\vec t\sigma}$ is true by the
  validity of the second premise and condition~(2); by the antecedent's
  congruence, $\rmA{k}{\num{\vec n}} \rmV{\top}{s_1} 1$.
\item \emph{Level-down} (\isn{sri\_lvl\_down}) gives
  $\isn{sri\_L}~(\mathrm{lv}(k))~(\rmA{k}{\num{\vec n}})$, and the semantic
  half gives $b\sigma \rmV{\top}{s} 1$.\qed
\end{enumerate}

\noindent
Step~4 is the only use of the table condition in the soundness proof: a true
antecedent at the top evaluation is moved to the level table, which the
semantic half reads, because it is guarded for its own level
(\cref{thm:app-rimp:levels}).  Step~4 is also the only use of the
assumptions of a valued package.  The
antecedent need not be decided.

\subsection{Consequences of soundness}
\label{sec:app-rimp:cons}

\begin{thm}[Derivability is truth, and the corollaries; classical]
\label{thm:app-rimp:cons}
In \isn{sri\_sound}:
\isastmt{sri-true-iff}
\isastmt{sri-consistent}
\isastmt{sri-no-contra}
\isastmt{sri-disj-prop}
\isastmt{sri-not-all-witness}
\isastmt{sri-ri-iff}
\isastmt{sri-ri-not-refuted}
\thmnames{\isn{sri\_true\_iff} and the corollaries}{The equivalence and its corollaries are also in the companion paper~\cite[subsections ``Soundness and consistency of the host'' and ``Completeness and the value congruence'']{siga-paper}; that a rule-implication is never refuted is in its text~\cite[subsection ``What a host offers and withholds'']{siga-paper}.  The certificate interface is this paper's, and the empty table's theorem is the analog of the companion paper's for its host with the fixed-point rule~\cite[theorem ``The empty table is \iga'']{siga-paper}.}
\end{thm}

\noindent
These are \cref{thm:sri-cons}.  Each rests on \isn{sri\_provable\_true}:
$\emptyset \vdash c$ gives $c \rmV{\top}{s} 1$ for some $s$ (the soundness
theorem at the empty context, the identity substitution, and the empty
satisfied set).

\paragraph{Proof.}
\begin{enumerate}
\item \isn{sri\_true\_iff}: \isn{sri\_provable\_true} one way,
  \cref{thm:app-rimp:complete} the other.
\item \isn{sri\_consistent}: a true $\mathbf 0 = \num{1}$ has the value $1$,
  and its two sides have the values $0$ and $1$ (\isn{rko\_eq\_inv},
  \isn{rko\_0\_inv}, \isn{rko\_num\_inv}); but the value of an equation is
  the Boolean value of the equality of its sides' values, here of $0 = 1$,
  which is $0$ (\isn{encode\_eq}).
\item \isn{sri\_no\_contra}: a true $\neg c$ gives $c \rmV{\top}{s'} 0$
  (\isn{rko\_not\_inv}), against the value $1$ by uniqueness
  (\cref{lem:app-rimp:det}).
\item \isn{sri\_disj\_prop}: a true disjunction has a true disjunct
  (\isn{rko\_or\_inv}); both disjuncts are well formed; completeness.
\item \isn{sri\_not\_all\_witness}: a true $\neg(\mathbf A \cdot u)$ gives
  $\mathbf A \cdot u \rmV{\top}{s'} 0$; by \isn{rko\_Aapp\_inv} the clause is
  \isn{rko\_allF} (the true clause gives $1$), which carries a proof list of
  $\emptyset \vdash \neg(u \cdot \num{n})$.  No completeness is used.
\item \isn{sri\_ri\_iff}: if the rule-implication at numerals is derivable, it is true;
  the clause elimination gives slot values $\vec n'$ of the numerals, which
  are $\vec n$ (\isn{sri\_num\_vals}), and the certificate.  Conversely,
  \cref{thm:app-rimp:rules} with $\emptyset \vdash \num{n}\,\jnat$.
\item \isn{sri\_ri\_not\_refuted}: a true $\neg\rmF{k}{\vec t}{b}$ would give the
  rule-implication the value $0$; but every value of a rule-implication is $1$
  (\isn{sri\_ri\_value}: the head of the spine is \isn{rkhI}~$k~\vec t$, so
  only \isn{rko\_riT} applies).  Rule-implications are true-only and never
  refuted, at any slots and any body.\qed
\end{enumerate}

\paragraph{The certificate interface and the restriction to \rga's language.}
Five fields of the interface \isn{sri\_cert\_iface} (a verbatim restatement of
the interface \isn{cert\_iface} of the coinduction paper's development, which
lies in a session that is not an ancestor) are the theorems above at the
readings $\mathrm{Tr}(c) \ldef (\emptyset \vdash c)$ and $\mathrm{Fa}(c) \ldef
(\emptyset \vdash \neg c)$: a derivable universal has a certificate at the
variable (\isn{sri\_cert\_allT}: lift and universal elimination at
$v_0\,\jnat$); the witness fact; the disjunction property; no contradiction;
\rga's theorems are the host's (\isn{sri\_cert\_rga}, the embedding).  The
remaining field, that $\mathrm{Tr}(\neg a)$ implies $\mathrm{Fa}(a)$, holds by
the definitions of the two readings.
\isastmt{sri-cert-iface-def}
\isastmt{sri-pg}
\noindent
The instance \isn{sri\_base\_gsem\_sound} concerns the restriction of the host
to judgments in \rga's language, with every host theorem in that language
taken as one extra step (\isn{sri\_bstep}; the step ignores its proof list).
It is a re-packaging of \isn{sri\_prf\_sound} through the agreement of the two
evaluations on \rga's well-formed expressions (\isn{sri\_base\_agree}); the
host's own step relation is not an instance (no instance of the locale
contains it at a nonempty table, \isn{sri\_not\_gsem\_sound}), and no
conservativity over \rga\ follows; at the type-layer table conservativity
fails (\cref{thm:gmd-nottot}).

\paragraph{The host is proof-grounded (\cref{thm:sri-pgh}).}  The
omega-model clause of \cref{thm:sri-pgh} is \isn{gs\_omega\_true} of the locale at this instance
(\isn{sri\_base\_omega\_true}).  The first clause of \cref{thm:sri-pgh}
composes three facts at a table computable on codes with a valued order
package: the host with no extra step is a host (\isn{rkr\_host}), its step
relation is primitive recursive on codes (\isn{n2pr\_rkr\_der}), and it is
sound (\isn{sri\_sound\_noX}); \isn{sgm\_pg\_iff} turns soundness at
primitive recursive steps into the predicate \isn{sgm\_pg}, by the
equivalence of soundness with the exactness of truth
(\isn{sri\_sound\_iff\_truths}).

\paragraph{The empty table (\cref{thm:sri-empty}).}  At the empty table with no extra step, the step relation, the
entailment and the evaluation are \rga's (\isn{sri\_empty\_eq}): the rows and
number induction collapse to \rga's rules at $E = \emptyset$
(\isn{sri\_empty\_wrows}, \isn{sri\_empty\_nind}), the two rules never fire
(\isn{sri\_empty\_I}, \isn{sri\_empty\_E}), and two mutual inductions identify
the evaluations with the certificate evaluation at \rga's step relation
(\isn{sri\_empty\_ev1}, \isn{sri\_empty\_ev2}).

\subsection{The table condition cannot be dropped; the fixed point has no value}
\label{sec:app-rimp:control}

\begin{thm}[Without a table condition, $0 = 1$; classical]
\label{thm:app-rimp:bad}
Let $\mathrm{ante}^{\mathrm{bad}}_k(\vec t) \ldef \rmF{k}{\vec t}{\mathbf 0 =
\num{1}}$ (\isn{sri\_bad\_ante}), at the one constant $10$ of arity $1$.  The
step relation built from these data with no extra step derives $\mathbf 0 =
\num{1}$ from no hypotheses; at the slot $\num{n}$ the antecedent is not
guarded for the rank of the constant $10$ and the slot level $n$, whatever
the rank function and $n$, at every order package whose reading at that rank
is irreflexive at $n$, the numeral order among them
(\isn{sri\_bad\_not\_gd\_num}); and no rank function and no order package
make the data a table:
\isastmt{sri-bad-bot}
\isastmt{sri-bad-not-gd}
\isastmt{sri-bad-not-tab}
\thmnames{\isn{sri\_bad\_bot}, \isn{sri\_bad\_not\_gd}, \isn{sri\_bad\_not\_tab}}{The same data are the companion paper's control of the guard condition, mechanized there separately~\cite[subsection ``The controls of the hypotheses of soundness'']{siga-paper}.}
\end{thm}

\noindent
This is \cref{thm:sri-bad}.  Conditions (1) to~(3) of
\cref{defi:app-rimp:tab} hold for these data (\isn{sri\_bad\_conds}).
Condition~(4) fails: the antecedent at the slot $\num{n}$ is the constant
$10$ applied to $\num{n}$ and then to the body, and the only clause that
admits a constant of the node's own rank, clause~(5) of
\cref{defi:app-rimp:gd}, asks for an argument below the slot level, which
here is $n$ itself, and $n$ is not below $n$ in an irreflexive reading
(\isn{sri\_bad\_not\_gd}, by the inversions
\isn{sri\_gd\_app\_inv} and \isn{sri\_gd\_c\_inv}).  The condition of tables
without self-mention fails as well, at the slot $\mathbf 0$ for every rank
function (\isn{sri\_bad\_lv\_fails}: the antecedent contains the constant
$10$ itself, whose rank is not below its own).  The theorem shows that the table condition cannot be dropped from the
soundness theorem; it does not show that the
restrictions of the guard discipline are necessary.  The facts of
\isn{sri\_tab} cannot be used for these data, since they
carry the table predicate, which includes the table condition; the proof
reads the definitional axioms of the step relation and of the two rules
directly (\isn{rk0\_derives}, \isn{rk0\_II}, \isn{rk0\_EI}).  The hypothesis
row and the well-formedness facts (\isn{rkw\_hyp}, \isn{wftx\_rk\_F},
\isn{wftx\_rk\_c}, \isn{sri\_F\_subf}), which depend only on $E$, are taken from
a genuine table with the same $E = \{10\}$, the one-constant table
\isn{sri\_tab\_tiny}.

\paragraph{Proof.}  Let $G \ldef \rmF{10}{[\mathbf 0]}{\mathbf 0 = \num{1}}$;
then $\mathrm{ante}^{\mathrm{bad}}_{10}([\mathbf 0]) = G$ by definition, and
$G$ is well formed at $\{10\}$.  The proof list has five entries, each one
step from the entries below it:
\begin{enumerate}
\item $\{G\} \vdash G$, by the hypothesis row \isn{rkw\_hyp};
\item $\{G\} \vdash \mathbf 0 = \num{1}$, by one elimination step whose two
  premises are both entry~(1): the rule-implication $G$, and its antecedent at the
  slot $\mathbf 0$, which is $G$;
\item $\emptyset \vdash \mathbf 0\,\jnat$, by \rga's rule \isn{pr\_0};
\item $\emptyset \vdash G$, by one introduction step from~(3) (the slot is a
  number) and~(2) (the body from the antecedent);
\item $\emptyset \vdash \mathbf 0 = \num{1}$, by one elimination step whose two
  premises are both entry~(4).
\end{enumerate}
The language guard of each of the three rule steps is the well-formedness
of $G$ at $\{10\}$.
The list is valid, and entry~(5) is its head.  \isn{sri\_bad\_not\_tab} is
proved from the table conditions alone, with no evaluation.  Suppose the
data were a table at a package and a rank function.  Of the three
alternatives of the accessibility condition~(5) at the constant $10$, the
second fails because the antecedent at the slot $\mathbf 0$ is an
application of the constant and not a conjunction, and the third fails by
\isn{sri\_bad\_lv\_fails}.  So the reading at the rank of the constant is
well founded, hence irreflexive, and \isn{sri\_bad\_not\_gd} at $n = 0$
contradicts condition~(4).  At a valued package the same conclusion also
follows through soundness (\isn{sri\_bad\_not\_tab\_sound}): were the data a
table, \isn{sri\_sound\_noX} and \isn{sri\_consistent} would contradict
\isn{sri\_bad\_bot}.\qed

\begin{thm}[The fixed point is no number; classical]
\label{thm:app-rimp:cfix}
In \isn{sri\_host}, let $k \in E$ have arity $1$ and let $Y \ldef
\mathsf{fix}(\lambda y.\, \rmF{k}{[y]}{\mathbf 0 = \num{1}})$
(\isn{sri\_cfix}, with \rga's fixed-point combinator
$\mathsf{fix}\,f = (\lambda((\uparrow\! f) \cdot (v_0 \cdot v_0))) \cdot
\mathsf{self}\,f$).  Then $Y$ has no value at any level parameter and any
admitted set; in \isn{sri\_sound}, neither $Y\,\jnat$ nor $\rmF{k}{[Y]}{b}$ is
derivable from no hypotheses, at any body $b$.
\isastmt{sri-cfix-no-value}
\isastmt{sri-cfix-not-N}
\thmnames{\isn{sri\_cfix\_no\_value}, \isn{sri\_cfix\_not\_N}, \isn{sri\_cfix\_F\_not\_derivable}}{The first fact is also in the companion paper, which uses the other two at its control table~\cite[subsection ``The strictness control'']{siga-paper}.}
\end{thm}

\paragraph{Proof.}  Strong induction on the step index $s$, with the motive
``$Y$ has no value at index $s$, for every value $r$''.  Suppose $Y
\rmV{L,K}{s} r$.
\begin{enumerate}
\item $Y$ is a $\beta$-redex, so $s = s_1 + 1$ and its reduct, which is
  $f \cdot Y$ for $f \ldef \lambda(\rmF{k}{[v_0]}{\uparrow(\mathbf 0 =
  \num{1})})$, has the value $r$ at $s_1$ (\isn{rko\_beta\_app\_inv}).
\item $f \cdot Y$ is a $\beta$-redex, so $s_1 = s_2 + 1$ and
  $\rmF{k}{[Y]}{\mathbf 0 = \num{1}}$ has the value $r$ at $s_2$
  (\isn{sri\_cbody\_bsub}).
\item The head of $\rmc{k} \cdot Y$ is \isn{rkhI}~$k~[Y]$
  (\isn{rkh\_spine\_c\_inv}), so the clause is \isn{rko\_riT}: $s_2 = s_3 +
  1$ and the slot $Y$ has a value at $s_3$.
\item $s_3 < s$, against the induction hypothesis.
\end{enumerate}
In the sound host, a derivable $Y\,\jnat$ would be true, so $Y$ would have a
value (\isn{sri\_tru\_N}); a derivable $\rmF{k}{[Y]}{b}$ would be true, and the
clause elimination would give $Y$ a value.\qed

\noindent
The strict introduction rule cannot fire at $Y$, since its slot is not a
number.  At a table whose antecedent at a slot is the slot itself, Curry's six
steps go through under the hypothesis $Y\,\jnat$
(\isn{sri\_cfix\_conditional}: $\{Y\,\jnat\} \vdash \mathbf 0 = \num{1}$), and
the elimination half uses no hypothesis on the slot (\isn{sri\_cfix\_elim});
neither fact is a derivation from no hypotheses.

\subsection{The type-layer table}
\label{sec:app-rimp:tab}

The type-layer table $\Tm$ reads the product clause of the relation of
Appendix~\ref{sec:app-codes:defs} at a former given by extension constants.  Its
definitions come from the generic layer of the reading at codes
(\isn{GMK\_Imp}): the relation \isn{rim\_per}~$\mathit{imp}~X~\tau~\rho~z~z'$
at a type $X$, a closing $\tau$, an environment $\rho$ and two codes, by
recursion on $X$, with the product clause
\[
\isn{rim\_per}~\mathit{imp}~(\Pi_A B)~\tau~\rho~z~z' = \forall x\,\forall
x'\,\forall w.\ \mathit{imp}\bigl(\isn{rim\_Dc}(A\tau),\, x, x', w,\,
\vec e,\ \isn{rim\_per}~\mathit{imp}~B~\ldots\bigr),
\]
where $\isn{rim\_Dc}(A\tau)$ is the domain with its free object variables
renumbered densely (the \emph{datum}), $\vec e$ the environment's entries at
those variables in order (the \emph{slots} \isn{rim\_U}), and the body the
relation of $B$ at the applications.  The hypothesis
\isn{rim\_hyp}~$\mathit{imp}~A~\tau~\rho~x~x'~w$ is the decided matrix
\isn{gmk\_mat} when $A$ is positive and the relation of $A$ at $x, x'$
otherwise.  The size \isn{rim\_tsz} counts type constructors (a product, a
dependent pair or a sum type is one more than the sum of its components'
sizes; an identity type one more than
its type; every base type is $1$), and is invariant under substitution,
renaming and renumbering (\isn{rim\_tsz\_subT}, \isn{rim\_tsz\_Dc}).

\begin{defi}[The type-layer table]
\label{defi:app-rimp:grk}
The constants are the codes $\isn{grk\_enc}(D, n) = 1000 + \langle \quo{D},
n\rangle$ of a datum and a number of slots, for an explicit numbering of the
type syntax with decoders (\isn{GRK\_Enc}: \isn{grk\_dec\_enc},
\isn{grk\_enc\_inj}, \isn{grk\_enc\_ge}).  The former is keyed by the datum
and the number of slots; arity, rank and antecedent are read off the key.
\isastmt{grk-imp-def}
\isastmt{grk-E-def}
\isastmt{grk-ar-def}
\isastmt{grk-lv-def}
\isastmt{grk-ante-def}
\thmnames{\isn{grk\_imp}, \isn{grk\_E}, \isn{grk\_ar}, \isn{grk\_lv}, \isn{grk\_ante}}{}
\end{defi}

\noindent
The antecedent unfolds \isn{rim\_hyp} at the former \isn{grk\_imp}, never at
the antecedent, so the definition is not circular.  The former is the host's
rule-implication at the key: $\isn{grk\_imp}~D~x~x'~w~\vec e~b =
\rmF{\isn{grk\_enc}(D, |\vec e|)}{x :: x' :: w :: \vec e}{b}$
(\isn{grk\_imp\_F}), and it obeys the substitution law of the generic layer
(\isn{grk\_imp\_S}, from the spine's substitution law).  The key includes the
number of slots so that the former is total with an equational substitution
law: at each slot count it agrees with the former keyed by the datum alone at
the key function $D' \mapsto \isn{grk\_enc}(D', |\vec e|)$
(\isn{grk\_imp\_impX}).  A former keyed by the datum alone uses one constant
at every slot count, so no single such instance agrees with \isn{grk\_imp} at
every slot count; this is an observation, not a stated theorem.

\begin{thm}[A table without self-mention, and a sound host; classical]
\label{thm:app-rimp:grk-tab}
The type-layer table is a table without self-mention, hence a table, so the
host with no extra step is sound for
the extended certificate evaluation and consistent:
\isastmt{grk-tab-lv}
\isastmt{grk-tab}
\isastmt{grk-sound}
\isastmt{grk-consistent}
\thmnames{\isn{grk\_tab\_lv}, \isn{grk\_tab}, \isn{grk\_sound}, \isn{grk\_consistent}}{}
\end{thm}

\noindent
\isn{grk\_tab\_lv} and \isn{grk\_tab} are printed at every order package
of \isn{sri\_ord}, since \isn{sri\_tab\_lvI} holds at every such package.
\isn{grk\_tab} is the table part of \isn{grk\_tab\_lv};
\isn{grk\_sound} is \isn{sri\_sound\_noX} at \isn{grk\_tab} at the numeral
order, with \isn{sri\_ord\_num} and \isn{sri\_ordv\_num};
\isn{grk\_consistent} is \isn{sri\_consistent} at that instance.

\paragraph{Proof of \isn{grk\_tab\_lv}.}  By \isn{sri\_tab\_lvI}
(\cref{thm:app-rimp:tab-lv}), from conditions (1) to~(3) and
\isn{ante\_lv}.  Fix $k \in \isn{grk\_E}$ and a slot list
of length $\isn{grk\_ar}(k)$; then $k = \isn{grk\_enc}(D, |\vec e|)$ and the
list is $x :: x' :: w :: \vec e$ (\isn{grk\_tab\_obtain}), and the antecedent
is $\isn{rim\_hyp}~\isn{grk\_imp}~D~\isn{gmsV}~\vec e~x~x'~w$
(\isn{grk\_ante\_slots}), at the identity closing \isn{gmsV}.
\begin{enumerate}
\item $10 \le k$: every code is at least $1000$ (\isn{grk\_enc\_ge}).
\item Substitution: \isn{rim\_hyp\_subf} at the former's substitution law
  \isn{grk\_imp\_S}.
\item Well-formedness: the graded closure (\cref{lem:app-rimp:Wlv}) at the
  signature $W = \rmW$ (a signature by \isn{gsig\_wftx}) and $L =
  \isn{rim\_tsz}~D$, whose former premise holds at every datum by
  \isn{grk\_imp\_W} (the constant is in \isn{grk\_E}, and spines of
  well-formed expressions are well formed, \isn{grk\_W\_spine}).
\item The condition \isn{ante\_lv}: the graded closure at the predicate $W =
  \rmok{\lambda j.\,\isn{grk\_lv}(j) < \isn{rim\_tsz}(D)}$ and $L =
  \isn{rim\_tsz}~D$.  This $W$ is a signature with \rga's head step
  (\isn{grk\_cod.grk\_gsig\_rk\_ok}); its former premise is
  \isn{grk\_imp\_ok}: a former at a datum $D'$ with $\isn{rim\_tsz}(D') <
  \isn{rim\_tsz}(D)$ has the constant $\isn{grk\_enc}(D', n)$, of rank
  $\isn{rim\_tsz}(D')$, and so satisfies $W$ when its components do.  The
  slots satisfy $W$ by the hypothesis of the condition, since
  $\isn{grk\_lv}(k) = \isn{rim\_tsz}(D)$.\qed
\end{enumerate}

\noindent
The facts about \isn{sri\_ok} of \isn{RK\_Tab} are stated inside the table
locale, so they are conditional on the table predicate being established;
the small locale \isn{grk\_cod} (\rga plus the assumption that the constants
lie above \rga's codes) restates the closure facts that step~4 uses
(\isn{grk\_ok\_subf}, \isn{grk\_ok\_subf\_rev}, \isn{grk\_ok\_bsub},
\isn{grk\_ok\_hstep}, \isn{grk\_ok\_hstep\_rev}).  The duplicate is
deliberate.

\begin{lem}[Relations and hypotheses are well formed at the signature; classical]
\label{lem:app-rimp:Wlv}
Let $W$ be a signature predicate (locale \isn{gsig}: among its laws, closure
under substitution of $W$-expressions and its converse, and under the head
step in both directions) and $L$ a number, and suppose that every former at a datum $D$
with $\isn{rim\_tsz}(D) < L$ satisfies $W$ when its components do.  Then for
every type $X$ with $\isn{rim\_tsz}(X) \le L$, every closing $\tau$, every
environment $\rho$ of $W$-expressions and every $W$-expressions $z, z'$, the
relation $\isn{rim\_per}~\mathit{imp}~X~\tau~\rho~z~z'$ satisfies $W$; and
likewise the hypothesis at $X$ for $W$-expressions $x, x', w$.
\thmnames{\isn{gsig.rim\_per\_Wlv}, \isn{gsig.rim\_hyp\_Wlv}}{}
\end{lem}

\paragraph{Proof.}  Induction on $X$ (\isn{gmk\_ty\_induct}) with the motive
``for all $\tau, \rho, z, z'$: if $\isn{rim\_tsz}(X) \le L$, $\rho$, $z$ and
$z'$ satisfy $W$, then so does the relation at $X$''.
\begin{enumerate}
\item \emph{Product} $\Pi_A B$, the case that introduces a former.  The
  environment lifted by three binders, and the bound variable $v_2$ in front
  of it, satisfy $W$ (\isn{W\_lift}); $\isn{rim\_tsz}(B) \le L$, so the
  hypothesis at $B$ gives the body, at the applications of the lifted codes
  to $v_2$ and $v_1$ (\isn{rim\_W\_cmApp}); the slots are lookups in the lifted
  environment (\isn{rim\_W\_cmLk}).  The datum $\isn{rim\_Dc}(A\tau)$ has the
  size of $A$, which is strictly below the size of $\Pi_A B$, hence below
  $L$, so the former premise applies; three universal quantifiers preserve
  $W$ (\isn{W\_allq}).
\item $\Sigma$, $+$ and identity: the hypotheses at the components, at the
  projections and compiled codes (\isn{rim\_W\_dfP}, \isn{rim\_W\_gmkC},
  \isn{rim\_W\_cmVal}).
\item $\NT$, the finite types and the remaining constructors: the relation
  contains no former and is closed by the kit's well-formedness lemmas.
\end{enumerate}
For the hypothesis: at a positive type it is the matrix, which contains no
former (\isn{rim\_mat\_W}); otherwise it is the relation at $x, x'$.\qed

\noindent
So the table is without self-mention because the hypothesis of the product
clause at
$D$ contains formers only at the data of the domains of products inside $D$,
which are strictly smaller.  The table condition follows
(\cref{thm:app-rimp:tab-lv}); the level slot, which at this table is the
first bound variable of the product clause, carries no bound.  The step relation does not use the rank
function \isn{grk\_lv}; that \isn{grk\_lv} is primitive recursive is a
prediction, not proved.

\subsection{The third instance}
\label{sec:app-rimp:read}

The generic reading of \cref{lem:app-codes:soundT} is stated in the
interface \isn{rim\_host\_top}: a strip calculus over a signature $W$, $HS$
(the kit locale \isn{rim\_kit}), with number induction at every body of the
signature (\isn{gcalc\_sig\_nind}), and a former $\mathit{imp}$ with four
laws.
\isastmt{rim-host-top-axioms-def}
\noindent
The generic theorem \isn{rim\_host\_top.rim\_soundT} reads every judgment of
the full universe-free calculus $\Mc$ over a valid context, with no guard on
product domains; it is \cref{lem:app-codes:soundT}, proved from the guarded
form \cref{lem:app-codes:soundG}, and the proof is not repeated here.  The third instance is that theorem at one host and former.

\begin{thm}[The third instance; classical]
\label{thm:app-rimp:read}
The host of the type-layer table, with no extra step, meets the interface at
its own signature and the former \isn{grk\_imp}, and every judgment of $\Mc$
derivable over a valid context holds in the reading:
\isastmt{grk-rim-host-top}
\isastmt{grk-soundT}
\thmnames{\isn{grk\_rim\_host\_top}, \isn{grk\_soundT}}{}
\end{thm}

\noindent
This is \cref{thm:grk-read}.  The instance theorem fills the interface as
follows; the reading is then \isn{rim\_soundT} at the instance.
\begin{enumerate}
\item $W \ldef \rmW$ and $HS \ldef \rmhs$ at $E = \isn{grk\_E}$, and the
  entailment is the host's, \isn{grk\_ent}.
\item The strip calculus (\isn{rim\_kit}): \isn{grk\_sig\_strip}, from the
  strip rule of the host with no extra step (\isn{sri\_gcalc\_sig\_strip\_noX},
  \isn{RK\_Strip}: hypotheses that do not satisfy $W$ can be dropped, by
  induction on proof lists).
\item Number induction at every body of the signature: \isn{grk\_sig\_nind},
  from the host's induction row (\isn{sri\_s\_nat\_ind\_sig}).
\item The former $\mathit{imp} \ldef \isn{grk\_imp}$, with the substitution
  law \isn{grk\_imp\_S} (\isn{top\_S}), the well-formedness law
  \isn{grk\_imp\_W} (\isn{top\_WW}), the introduction \isn{grk\_imp\_I} from
  the host's rule \isn{sri\_ir\_I} through \isn{grk\_imp\_F} (\isn{top\_I}:
  the three bound variables and the slots derivably numbers), and the
  elimination \isn{grk\_imp\_E} from \isn{sri\_ir\_E} (\isn{top\_E}).
\end{enumerate}
The reading uses the two rules of the host, not its soundness: the test
theory \isn{GRK\_Check} checks at build time that none of \isn{grk\_sound},
\isn{sri\_sound\_noX}, \isn{sri\_prf\_sound} and \isn{sri\_provable\_true}
lies in the cone of \isn{grk\_soundT}.  \rga's implication rules \isn{ir\_impI1} and
\isn{ir\_impI2} do occur in the cone, inside transferred \rga lemmas of the
kit (an observation recorded in \isn{GRK\_Check}, not a test); the product clause of the reading contains no implication of \rga.
Spelled out at element judgments (\isn{grk\_soundT\_El}), the reading says:
for every pair of related closings $(\tau, \rho)$, $(\tau', \rho')$ of the
erased context over a host context $\Theta$, the host derives
$\isn{rim\_per}~\isn{grk\_imp}~A~\tau~\rho~(\mathcal C(a\tau, \rho))~(\mathcal
C(a\tau', \rho'))$, a derivation in \rgaRIM.
\isastmt{grk-soundT-El}

\subsection{Values and consistency}
\label{sec:app-rimp:val}

\begin{lem}[Numerals and existential witnesses in a sound host; classical]
\label{lem:app-rimp:wit}
In \isn{sri\_sound}: (i) if $\emptyset \vdash \num{a} = \num{b}$ then $a = b$;
(ii) if $\emptyset \vdash \exists D$ (the existential $\neg\mathbf
A\cdot\lambda\neg D$) then $\emptyset \vdash D[\num{n}]$ for some $n$.
\thmnames{\isn{grk\_rk\_num\_eq}, \isn{grk\_rk\_exq\_wit}}{}
\end{lem}

\paragraph{Proof.}  (i) \isn{sri\_provable\_true} and the inversion of the
equation, as for \isn{sri\_consistent}.  (ii) \isn{sri\_not\_all\_witness} gives
$n$ with $\emptyset \vdash \neg((\lambda\neg D) \cdot \num{n})$; one head step
\isn{hsx\_beta} with \isn{kS.ir\_conv\_negE} gives $\emptyset \vdash
\neg\neg D[\num{n}]$, and \isn{kS.ir\_dnegE} removes the double negation.  No
witness property is assumed: the witness for closed existentials is a theorem
of every host sound for the extended certificate evaluation.\qed

\begin{thm}[Numeral values in the host; classical]
\label{thm:app-rimp:codeval}
For a closed element $c$ of $\NT$ in $\Mc$, the host derives the relation of
$\NT$ at the compiled code (totality, an existential with no numeral named),
and exactly one numeral value of that code; likewise for a closed $f : \NT
\to \NT$ at every numeral argument $m$.
(In the displays, \isn{gpg\_ctl\_PiNN} abbreviates the type $\NT \to \NT$,
\isn{gmlPi gmlNat gmlNat}.)
\isastmt{grk-total-N}
\isastmt{grk-codeval-N}
\isastmt{grk-codeval-fun}
\thmnames{\isn{grk\_total\_N}, \isn{grk\_codeval\_N}, \isn{grk\_codeval\_fun}}{}
\end{thm}

\noindent
This is \cref{thm:grk-codeval}, at the host.  The value is the numeral value
of the compiled code under the machine; nothing here is a reduction on source
terms.

\paragraph{Proof.}
\begin{enumerate}
\item \emph{Totality.}  The reading at the closed judgment $\vdash c : \NT$
  (\isn{grk\_closed\_El}, the reading at the empty context and the empty
  closings, \isn{grk\_Rel\_closed}) is \isn{grk\_total\_N}: the relation
  of $\NT$ at two codes is $\isn{dper}~\mathrm{DN}~z~z' = \exists v.\,
  (\Val(z, v) \land \Val(z', v))$.
\item \emph{A numeral} (\isn{grk\_dperN\_val}).  \cref{lem:app-rimp:wit}(ii)
  at this existential gives $n$ with the host deriving the conjunction at
  $\num{n}$ (\isn{gmk\_bs\_and}, \isn{gmk\_bs\_cmVal}); the two conjunction
  eliminations give $\emptyset \vdash \Val(\Ccl{c}, \num{n})$.
\item \emph{Uniqueness} (\isn{grk\_val\_unique}).  From $\Val(\Ccl{c},
  \num{a})$ and $\Val(\Ccl{c}, \num{b})$ and $\Ccl{c}\,\jnat$, the host
  derives $\num{a} = \num{b}$ (\isn{grk\_cm\_val\_fun0}: the value relation is
  functional, by the kit lemma \isn{rim\_cm\_val\_fun}; a derivation in
  \rgaRIM); \cref{lem:app-rimp:wit}(i) gives $a =
  b$.
\item \emph{Functions.}  The closed reading at $\NT \to \NT$ and the product
  elimination of the reading at the numeral code $\mathrm{cmNum}(\num{m})$
  (\isn{grk\_pi\_E0}, the host's rule-implication elimination at the
  constant of the domain) give \isn{grk\_total\_fun}; steps~2 and~3 at the
  application code.\qed
\end{enumerate}

\paragraph{The quantified totality sentence.}  The statement
(\cref{thm:grk-total}) is:
\isastmt{grk-total-fun-all}
\isn{grk\_total\_fun\_all} runs the three steps of the
quantified sentence at \rga\ (Appendix~\ref{sec:app-codes:val}) in the host,
at $\Theta = \{v_0\,\mathsf N\}$ and $F = \Ccl{f}$.  (1) The host's closed
reading at $\NT \to \NT$ at the context $\Theta$ (\isn{grk\_closed\_El0}).  (2)
The number facts $v_0\,\mathsf N$ and $\hat v_0\,\mathsf N$ are \rga\
derivations (\isn{ir\_hyp}, \isn{cm\_codes\_N}) carried into the host
(\isn{grk\_embed}); the relation at $\NT$ relates $\hat v_0$ to itself
(\isn{gKt.rim\_N\_val}, in the interpretation \isn{gKt} of \isn{rim\_host} at
the host with no extra step); the compiled code is a number
(\isn{grk\_C\_N0}); the host's product elimination \isn{grk\_pi\_E0} gives
$\Theta \vdash \per{\NT}(\cmapp{F}{\hat v_0}, \cmapp{F}{\hat v_0})$.  (3) The
host's universal introduction at an open context (\isn{gKt.ir\_allI\_open})
concludes the universal from no hypotheses.  The sentence is well formed in
\rga's syntax for every compiled object (\isn{grk\_total\_fun\_all\_wft}, from
\isn{gmkC\_wft}).\qed

\begin{thm}[The value statements as derivations in \rga; classical]
\label{thm:app-rimp:codeval-rga}
The value statements of \cref{thm:app-rimp:codeval} hold as derivations in
\rga:
\isastmt{grk-codeval-N-rga}
\isastmt{grk-codeval-fun-rga}
\thmnames{\isn{grk\_codeval\_N\_rga}, \isn{grk\_codeval\_fun\_rga}}{}
\end{thm}

\noindent
This is \cref{thm:grk-codeval-rga}.
The two statements are the same HOL propositions as \isn{gpg\_codeval\_N\_oga}
and \isn{gpg\_codeval\_fun\_oga}, proved through \oga's omega-soundness; the
identity is checked at build time by the test theory \isn{GRK\_Same}, up to
renaming of bound variables.  The
proof below is a second proof, free of omega-soundness and of the totality
rule.  It adds \rga's closed-value theorem, which rests on \rga's soundness
and completeness at closed values for \rga's own evaluation.

\paragraph{Proof.}  The core is \isn{grk\_cmVal\_rga}: if $\emptyset
\vdash_{\mathrm{RGA}} c\,\jnat$ and the host derives $\Val(c, \num{n})$, then
$\emptyset \vdash_{\mathrm{RGA}} \Val(c, \num{n})$.
\begin{enumerate}
\item $\Val(c, \num{n})$ is the existential $\exists k.\,
  \mathrm{run}(c, k) = \mathrm{vst}(\num{n})$ over the machine's run
  (\isn{gmk\_cmVal\_exq}).  \cref{lem:app-rimp:wit}(ii) gives $k$ with the
  host deriving $\mathrm{run}(c, \num{k}) = \mathrm{vst}(\num{n})$.
\item Both sides are \rga numbers (\isn{gmk\_run\_N}, \isn{gmk\_vst\_N}), so
  \rga's closed-value theorem (\isn{closed\_val}: $\emptyset
  \vdash_{\mathrm{RGA}} C\,\jnat$ gives $\emptyset \vdash_{\mathrm{RGA}} C =
  \num{v}$ for some $v$) gives $p$ and $q$ with $\emptyset
  \vdash_{\mathrm{RGA}} \mathrm{run}(c, \num{k}) = \num{p}$ and $\emptyset
  \vdash_{\mathrm{RGA}} \mathrm{vst}(\num{n}) = \num{q}$.
\item Embedded in the host (\isn{grk\_embed}) and chained with step~1 by
  symmetry and transitivity, the host derives $\num{p} = \num{q}$, so $p =
  q$ by \cref{lem:app-rimp:wit}(i).
\item In \rga, $\mathrm{run}(c, \num{k}) = \mathrm{vst}(\num{n})$ by
  transitivity from step~2, and the existential introduction at
  $\num{k}\,\jnat$ (\isn{gmk\_exqI}) gives $\Val(c, \num{n})$.
\end{enumerate}
For \isn{grk\_codeval\_N\_rga}: the compiled code is an \rga number
(\isn{gmkC\_N}); \cref{thm:app-rimp:codeval} gives the host's numeral $n$, the
core gives the \rga derivation, and uniqueness embeds any other \rga value
into the host and applies \isn{grk\_val\_unique}.  The function form is the
same at the application code.\qed

\begin{thm}[Consistency of the universe-free calculus; classical]
\label{thm:app-rimp:con-calc}
The calculus $\Mc$ derives no closed element of the empty type, and does not
derive $\mathbf 0 = \Sx\,\mathbf 0 : \NT$:
\isastmt{grk-consistent-calc}
\thmnames{\isn{grk\_consistent\_calc}}{}
\end{thm}

\noindent
This is \cref{thm:grk-con}.  The statement is the same HOL proposition as
\isn{gma\_consistent} at \oga (checked by the test theory \isn{GRK\_Same}); this is a
second proof, free of omega-soundness and of the totality rule.

\paragraph{Proof.}
\begin{enumerate}
\item A closed element $c$ of the empty type: the closed reading gives the
  relation of $\Fin{0}$ at $\Ccl{c}, \Ccl{c}$, both numbers
  (\isn{grk\_C\_N0}); the refutation of the empty type's relation
  (\isn{grk\_fin0\_E0}, the generic \isn{rim\_fin0\_E} of the reading) derives
  every well-formed formula, in particular $\mathbf 0 = \num{1}$, against
  \isn{grk\_consistent}.
\item A derivation of $\vdash \mathbf 0 = \Sx\,\mathbf 0 : \NT$: the closed
  reading at the judgmental equation gives the relation of $\NT$ at the codes
  of $\mathbf 0$ and of $\Sx\,\mathbf 0$ (\isn{gmkC\_zero}, \isn{gmkC\_suc});
  the refutation \isn{grk\_N01\_E0} (the generic \isn{rim\_N01\_E}) derives
  $\mathbf 0 = \num{1}$, against \isn{grk\_consistent}.\qed
\end{enumerate}

\noindent
Consistency of the host, and so of the reading, rests on the host's soundness
with the table condition (\cref{thm:app-rimp:sound,thm:app-rimp:grk-tab}).
A worked instance (\isn{GRK\_Ex}): the element $\lambda f.\, f\,\mathbf 0$ of
$(\NT \to \NT) \to \NT$ applied to the identity is read through the
rule-implication constant of the datum $\NT \to \NT$, of rank~3, and the
numeral given by the value theorem is exactly $0$:
\isastmt{grk-ex-app-zero}

\subsection{Fixed points at the product former}
\label{sec:app-rimp:curry}

\begin{thm}[The fixed point at the product former; classical]
\label{thm:app-rimp:curry}
Let $Y_{D,n} \ldef \mathsf{fix}(\lambda y.\,\isn{grk\_imp}~D~y~y~y~(y,
\ldots, y)~(\mathbf 0 = \num{1}))$ with $n$ copies in the slot list
(\isn{grk\_curryN}), and $Y_D \ldef Y_{D,0}$ (\isn{grk\_curry}).  At every
datum $D$ and every $n$, the fixed point has no value at the top evaluation,
is not derivably a number, and the former at it is not derivable at any body:
\isastmt{grk-curry-no-value}
\isastmt{grk-curry-not-N}
\isastmt{grk-curry-former-not-derivable}
\isastmt{grk-curryN-former-not-derivable}
\thmnames{\isn{grk\_curry\_no\_value}, \isn{grk\_curry\_not\_N}, \isn{grk\_curry\_former\_not\_derivable}, \isn{grk\_curryN\_former\_not\_derivable}}{}
\end{thm}

\noindent
These are the first four statements of \cref{thm:grk-curry}; the fifth
is the next theorem.
The reading uses the key $(D, n)$ with $n$ the number of free object
variables of the domain, so the key $(D, 0)$ is the product former at every
closed datum.  The fixed point sits in the slots: it fills all $3 + n$ of
them, and is not the antecedent.

\paragraph{Proof.}
\begin{enumerate}
\item \emph{At every table} (\isn{sri\_host.grk\_cfix\_no\_value}): for $k \in
  E$ of positive arity, the fixed point
  $\mathsf{fix}(\lambda y.\,\rmF{k}{(y, \ldots, y)}{\mathbf 0 = \num{1}})$
  with every slot filled has no value at any $L$ and $K$.  The proof of
  \cref{thm:app-rimp:cfix} goes through unchanged with the replicated slot
  list (\isn{grk\_cbody\_bsub}): after two $\beta$-inversions the clause
  \isn{rko\_riT} gives the first slot, the fixed point itself, a value at a
  smaller index.
\item \emph{At the key} $(D, n)$: $Y_{D,n}$ is that fixed point at the
  constant $\isn{grk\_enc}(D, n)$, of arity $3 + n$ (\isn{grk\_curryN\_eq},
  \isn{grk\_rep\_slots}, \isn{grk\_imp\_F}).  The three statements follow by
  \isn{grk\_sound}, as in \cref{thm:app-rimp:cfix}
  (\isn{sri\_sound.grk\_cfix\_not\_N}, \isn{grk\_cfix\_F\_not\_derivable}).
  The statements at $Y_D$ are the case $n = 0$ (\isn{grk\_curry\_N0}).\qed
\end{enumerate}

\begin{thm}[The fixed point as a hypothesis derives $0 = 1$; classical]
\label{thm:app-rimp:curry-hyp}
At the closed datum $D = \Pi_{\Fin{0}}\Fin{0}$, the fixed point as a
hypothesis derives $\mathbf 0 = \num{1}$:
\isastmt{grk-curry-hyp-bot}
\thmnames{\isn{grk\_curry\_hyp\_bot}}{}
\end{thm}

\paragraph{Proof.}
\begin{enumerate}
\item \emph{The relation of $D$ at any two well-formed expressions}
  (\isn{grk\_PiFin0\_rel}), a derivation in \rgaRIM.  The product
  introduction of the reading (\isn{rim\_pi\_I}) asks for the body under the
  three bound variables, as numbers, and the hypothesis at the domain.  The
  hypothesis gives the relation of $\Fin{0}$ at $v_2, v_1$
  (\isn{rim\_hyp\_per}), and the refutation of the empty type's relation
  (\isn{rim\_fin0\_E}) derives the body.
\item \emph{The antecedent.}  $D$ is not positive, so its hypothesis at
  $Y_D, Y_D, Y_D$ is the relation of $D$ at $Y_D, Y_D$ (\isn{rim\_hyp\_def}),
  derivable by step~1 under the hypothesis $Y_D$.
\item \emph{The elimination half} (\isn{grk\_curry\_elim}, from
  \isn{sri\_host.grk\_cfix\_elim}): from the hypothesis $Y_D$, two head steps
  (\isn{grk\_cfix\_step1}, \isn{grk\_cfix\_step2}) and \isn{kS.ir\_convE}
  give the former at $Y_D$ with body $\mathbf 0 = \num{1}$; the elimination
  rule with the antecedent as a further hypothesis gives $\mathbf 0 =
  \num{1}$.
\item A cut of step~3 against step~2.\qed
\end{enumerate}

\noindent
The control is live and harmless: $Y_D$ itself is not derivable
(\isn{grk\_curry\_independent}), so the host stays consistent.  The
conditional derivation of \isn{sri\_cfix\_conditional} does not transfer to this
table: it uses that the antecedent at a slot is the slot, and here the
antecedent is the relation's hypothesis at the datum, which reads its slots
only as codes.  No theorem states that the conditional derivation fails.

\subsection{Enumerability}
\label{sec:app-rimp:re}

\begin{defi}[Tables computable on codes]
\label{defi:app-rimp:tab-re}
The locale \isn{sri\_tab\_re} adds to a table two code functions
$\mathrm{arC}$ and $\mathrm{anteC}$, with: membership in $E$ is primitive
recursive at every number (\isn{pr\_mem}); $\mathrm{arC}$ and
$\mathrm{anteC}$ are primitive recursive (\isn{pr\_arC}, \isn{pr\_anteC});
$\mathrm{arC}$ agrees with the arity on $E$ (\isn{arC\_ar}); and
$\mathrm{anteC}(k, \quo{\vec t}) = \quo{\rmA{k}{\vec t}}$ for $k \in E$ and
$|\vec t| = \mathrm{ar}(k)$ (\isn{anteC\_ante}).  The rank function is not
assumed to be primitive recursive: the step relation never reads it.  The
locale extends \isn{sri\_tab}, so its tables may have self-mention, and it
is at any order package.  The locale \isn{sri\_tab\_rev} adds that the
package is valued; it holds the facts about these tables that are proved
through soundness (\cref{thm:app-rimp:gap-host}).
\isastmt{sri-tab-re-axioms-def}
\isastmt{sri-tab-rev-def}
\thmnames{\isn{sri\_tab\_re}}{}
\end{defi}

\noindent
The arity and the antecedent enter through code functions that agree with them
on the domain of the two rules, because a table's antecedent may be
unspecified elsewhere (the type layer's reads its first three slots by list
indexing).

\begin{thm}[Enumerability; classical]
\label{thm:app-rimp:re}
In \isn{sri\_tab\_re}, with no extra step, the step relation is primitive
recursive on codes, and derivability is recursively enumerable (\isn{renp}):
\isastmt{n2pr-rkr-der}
\isastmt{rkr-entails-re}
\thmnames{\isn{n2pr\_rkr\_der}, \isn{rkr\_entails\_re}}{The companion paper states the step check for every extra step with a primitive recursive detector, and enumerability at the fixed-point rule~\cite[lemma ``The step check''; proposition ``Enumerable theorems, no bivalence'']{siga-paper}.}
\end{thm}

\noindent
This is \cref{thm:sri-re}.  The proof of \isn{n2pr\_rkr\_der} is a structured
sketch: the detectors of the twelve rows and of number induction are
generated.  The proof of \isn{rkr\_entails\_re} from it is written in full.

\paragraph{Proof of \isn{n2pr\_rkr\_der} (structured sketch).}  The step
relation with no extra step is the disjunction of \rga's step relation, the
rows, number induction, the two rules and the empty relation
(\isn{rkr\_der\_iff}).  The characteristic function of each disjunct on the
codes of a proof list with a context and of a conclusion
(\isn{try\_rule}) is primitive recursive, and so is their disjunction
(\isn{n2pr\_or}).
\begin{enumerate}
\item \rga's step relation: \rga's checker, unchanged (\isn{n2pr\_derives}).
\item The head step at a set with a primitive recursive membership test is
  primitive recursive (\isn{rkr\_n2pr\_hstepx}, a membership-premise copy of
  the head-step facts of the set calculus's enumerability development, which
  assume a finite set and use finiteness only through the membership test);
  so is $\rmW$ (\isn{n2pr\_wftxI}).
\item The twelve rows and number induction: the theory \isn{RKR\_Rows} is
  generated by \isn{tools/gen\_rows.py} from the clause forms and detectors
  of the set calculus (\isn{GZRE\_Clauses}, \isn{GZRE\_RowsA},
  \isn{GZRE\_RowsB}, \isn{GZRE\_RowsH}), with the set calculus's
  well-formedness and head step replaced by $\rmW$ and $\rmhs$.  For each row
  it states the clause in proof-list form, its detector (data read off the
  conclusion, or premises searched in the proof list), the detector's
  primitive recursiveness and its equivalence with the clause; then the rows
  are equivalent to the disjunction of the clauses (\isn{sri\_wrows\_iff},
  \isn{sri\_nind\_iff}) and primitive recursive (\isn{n2pr\_rk\_wrows},
  \isn{n2pr\_rk\_nind}).
\item The two rules, by detectors through a spine destructor
  (\isn{RKR\_Spine}, \isn{RKR\_IE}).  The destructor \isn{rkr\_sp} reads an
  expression as a head and an argument list, and is primitive recursive on
  codes (\isn{n2pr\_rkr\_sp}, through the structural recursion on term codes
  \isn{primrec\_trmf}).  An expression is read as a rule-implication (\isn{rkr\_isFC})
  when its head is $\rmc{k}$ for $k \in E$ (primitive recursive by
  \isn{pr\_mem}) and it has $\mathrm{arC}(k) + 1$ arguments; then the slots
  are the first $\mathrm{arC}(k)$ arguments and the body the last.  The
  introduction detector \isn{rkd\_I} checks the reading and the language
  guard ($\rmW$ of the conclusion, primitive recursive by step~2), looks up $\Gamma
  \vdash t\,\jnat$ in the proof list for every slot, computes the
  antecedent's code by $\mathrm{anteC}$, and looks up the premise with the
  decoded antecedent as an extra hypothesis.  The elimination detector
  \isn{rkd\_E} searches two premises at the conclusion's context
  (\isn{bounded\_rule2}): a rule-implication that satisfies $\rmW$ and whose
  body is the conclusion, and
  its computed antecedent.  On rule-implications the code readings agree with the true
  ones by \isn{arC\_ar} and \isn{anteC\_ante} (\isn{rkr\_C\_eq}); so each
  detector is equivalent to its rule (\isn{rkd\_I\_iff}, \isn{rkd\_E\_iff},
  each by the inversion of the rule and \isn{rkr\_isF\_E}) and primitive
  recursive (\isn{n2pr\_rkd\_I}, \isn{n2pr\_rkd\_E}).\qed
\end{enumerate}

\paragraph{Proof of \isn{rkr\_entails\_re}.}
\begin{enumerate}
\item The step relation in composition form (\isn{rkr\_der\_pr}: primitive
  recursive functions for the list, the context and the conclusion give a
  primitive recursive characteristic function of the step) makes the step
  relation an instance of the generic proof-list layer
  \isn{prf\_derives\_primrec}.
\item Let $\mathrm{sf}(x, y) \ldef 2$ if the decoding of $y$ is a proof
  list $P$ with $P : \mathrm{decode}(\mathrm{cpx}\,x) \vdash
  \mathrm{decode}(\mathrm{cpy}\,x)$, and $0$ otherwise (\isn{rkr\_sfPfJ}).
  It is primitive recursive (\isn{rkr\_sfPfJ\_n2pr}): \isn{n2pr\_provesI} of
  the layer, at primitive recursive decoders of proof lists, contexts and
  expressions (codes outside the range decode to defaults).
\item $z$ is in the domain of $\mathrm{sf}$ exactly when the host derives the
  decoding of $\mathrm{cpy}\,z$ from the decoding of $\mathrm{cpx}\,z$
  (\isn{rkr\_sfdomp}): a witness $y$ decodes to a proof list
  (\isn{prf\_derives.entails\_provesI}); conversely the code of a proof list
  is a witness (\isn{decode\_encode}).
\item By \isn{renpI}, steps~2 and~3 give \isn{rkr\_entails\_re}: derivability
  is the domain of the primitive recursive $\mathrm{sf}$.  The set of indices
  at which the host derives the universal of the halting family, $\{x \mid
  \emptyset \vdash \mathrm{ouniv}\, x\}$, is then recursively enumerable too (\isn{rkr\_ouniv\_re}, by \isn{renp\_ent\_ouniv}:
  precompose with the
  primitive recursive code of $\langle \quo{\emptyset}, \quo{\mathrm{ouniv}\,
  x}\rangle$).\qed
\end{enumerate}

\noindent
Enumerability here is the domain of a primitive recursive step function over
codes of proof lists, with junk codes decoding to defaults; it uses no
soundness.  The halting family and its universal are
\isastmt{ofam-def}
\isastmt{ouniv-def}
\noindent
so that $\mathrm{ofam}(x) \cdot \num{n}$ says that the diagonal computation at
$x$ has not halted by stage $n$, and \rga derives the instance exactly when
$\mathrm{sfApp}\langle x, x\rangle\, n = 0$ (\isn{ofam\_inst\_iff}).

\subsection{The abstract obstruction and the halting gap}
\label{sec:app-rimp:gap}

\begin{thm}[The abstract gap lemma; classical]
\label{thm:app-rimp:gap}
Let $\mathrm{Tr}$, $\mathrm{Fa}$ and $\mathrm{Cert}$ be predicates on
expressions, $D$ a predicate on numbers, $u$ a family of expressions indexed
by numbers, and $N\!H$ a set of numbers, such that:
\begin{enumerate}
\item[(allT)] $\mathrm{Tr}(\mathbf A \cdot w)$ implies $\mathrm{Cert}(w)$;
\item[(allF)] $\mathrm{Fa}(\mathbf A \cdot w)$ implies
  $\mathrm{Fa}(w \cdot \num{n})$ for some $n$;
\item[(inst)] $\mathrm{Fa}(u(x) \cdot \num{n})$ implies $x \notin N\!H$;
\item[(env)] $\mathrm{Cert}(u(x))$ implies $D(x)$;
\item[(pi1)] $D(x)$ implies $x \in N\!H$;
\item[(re)] $D$ is recursively enumerable
  (\isn{renp});
\item[(nre)] $N\!H$ is not recursively enumerable
  (\isn{rens}).
\end{enumerate}
Then some $x \in N\!H$ has neither $\mathrm{Tr}(\mathbf A \cdot u(x))$ nor
$\mathrm{Fa}(\mathbf A \cdot u(x))$.
\thmnames{\isn{cert\_sem\_gap}}{Also in the companion paper~\cite[lemma ``The gap, abstractly'']{siga-paper}.}
\end{thm}

\paragraph{Proof.}  Suppose every $x \in N\!H$ has $\mathrm{Tr}(\mathbf A
\cdot u(x))$ or $\mathrm{Fa}(\mathbf A \cdot u(x))$.  Then $N\!H$, as a
predicate, equals $D$.
\begin{enumerate}
\item Let $x \in N\!H$.  If $\mathrm{Tr}(\mathbf A \cdot u(x))$, then
  (allT) and (env) give $D(x)$.  If $\mathrm{Fa}(\mathbf A \cdot u(x))$, then
  (allF) gives $n$ with $\mathrm{Fa}(u(x) \cdot \num{n})$, and (inst) gives $x
  \notin N\!H$, a contradiction; so $D(x)$ holds in this case too.
\item Conversely $D(x)$ gives $x \in N\!H$ by (pi1).
\end{enumerate}
So $N\!H$ is recursively enumerable by (re) (\isn{rens} is \isn{renp} of the
membership predicate), against (nre).\qed

\begin{thm}[A gap at the halting family; classical]
\label{thm:app-rimp:gap-host}
In \isn{sri\_tab\_rev}, a table computable on codes at a valued package,
with no extra step:
\isastmt{rkr-halting-undecided}
\isastmt{rkr-no-biv}
\isastmt{rkr-ati-not-admissible}
\thmnames{\isn{rkr\_halting\_undecided}, \isn{rkr\_no\_biv}, \isn{rkr\_ati\_not\_admissible}}{}
\end{thm}

\noindent
This is \cref{thm:sri-gap}.

\paragraph{Proof.}  \cref{thm:app-rimp:gap} at the readings
$\mathrm{Tr}(c) \ldef (\emptyset \vdash c)$, $\mathrm{Fa}(c) \ldef (\emptyset
\vdash \neg c)$, $\mathrm{Cert}(w) \ldef (\emptyset \vdash \mathbf A \cdot w)$,
$D(x) \ldef (\emptyset \vdash \mathrm{ouniv}\,x)$, $u \ldef \mathrm{ofam}$ and
$N\!H \ldef -\mathrm{diagK}$.  The seven hypotheses are discharged as follows;
the host is sound by \isn{sri\_sound\_noX} (\isn{rkr\_sound}), which is
where the valued package is used.
\begin{enumerate}
\item (allT): $\mathrm{Cert}$ is $\mathrm{Tr}$ at the universal.
\item (allF): the witness fact \isn{sri\_not\_all\_witness}.
\item (inst): let $\emptyset \vdash \neg(\mathrm{ofam}(x) \cdot \num{n})$ and
  suppose $x \notin \mathrm{diagK}$.  Then $\mathrm{sfApp}\langle x,
  x\rangle\, n = 0$ (\isn{compl\_diagK\_iff}), so \rga derives
  $\mathrm{ofam}(x) \cdot \num{n}$ (\isn{ofam\_inst\_iff}), the host derives
  it by the embedding, and \isn{sri\_no\_contra} gives a contradiction.
\item (env): $\mathrm{ouniv}\,x = \mathbf A \cdot \mathrm{ofam}(x)$ by
  definition.
\item (pi1), \isn{rkr\_ouniv\_sound}: let $\emptyset \vdash
  \mathrm{ouniv}\,x$, and suppose $\mathrm{sfApp}\langle x, x\rangle\, n \ne
  0$ for some $n$.  Universal elimination at the embedded $\emptyset
  \vdash_{\mathrm{RGA}} \num{n}\,\jnat$ gives $\emptyset \vdash
  \mathrm{ofam}(x) \cdot \num{n}$.  \rga refutes that instance
  (\isn{rkr\_ofam\_inst\_refute}: \rga's own evaluation gives it the value
  $0$, \isn{ofam\_app\_osr}, and \rga's value-completeness
  \isn{rga\_complete\_val} with \isn{ir\_false\_eqE} derives the negation), and
  the embedding and \isn{sri\_no\_contra} give a contradiction.  So every
  stage is $0$ and $x \in -\mathrm{diagK}$.  The consistency used,
  \isn{sri\_no\_contra}, comes from soundness for the extended certificate
  evaluation; no omega-soundness enters.
\item (re): \isn{rkr\_ouniv\_re} (\cref{thm:app-rimp:re}).
\item (nre): \isn{not\_rens\_compl\_diagK}.
\end{enumerate}
That gives \isn{rkr\_halting\_undecided}.  For \isn{rkr\_no\_biv}: the
bivalence instance $(\mathbf A \cdot \mathrm{ofam}(x))\,\jbool$ is the
disjunction $\mathbf A \cdot \mathrm{ofam}(x) \lor \neg(\mathbf A \cdot
\mathrm{ofam}(x))$, and the disjunction property would give one of the two
disjuncts.  For \isn{rkr\_ati\_not\_admissible}: \rga derives the premise of
the totality induction rule at $\mathrm{ofam}(x)$ for every $x$
(\isn{ofam\_ati\_premise}), the host by the embedding; if the rule were
admissible at $\Gamma = \emptyset$, its conclusion, the bivalence instance,
would be derivable at the index of \isn{rkr\_no\_biv}.\qed

\noindent
The totality induction rule is the form \isn{ir\_allTI} of
\isn{gcalc\_ati}; ``not admissible'' means that one instance of its
conclusion, whose premise is derivable, is not derivable.  \rga's evaluation
enters through \isn{ofam\_inst\_iff} and \isn{rkr\_ofam\_inst\_refute}, by
\rga's soundness and completeness for its own evaluation.  The test theory
\isn{RKR\_Check} checks that no fact of a theory whose name begins with
\isn{RGA\_Omega\_}, none of a list of omega-soundness facts and no proposition
mentioning \rga's omega valuation lies in the cone, and that the facts of the
theory \isn{RGA\_Omega} in the cones lie among seventeen listed ones.

\subsection{The universal table and uniformity}
\label{sec:app-rimp:univ}

\begin{defi}[The universal table]
\label{defi:app-rimp:rku}
The constants are the codes $k \ge 1000$.  The code $k - 1000$ is read as a
pair carrying the code of a template expression $T_k \ldef
\mathrm{decode}(\mathrm{cpx}(k - 1000))$ (\isn{rku\_T}), an arity
$\mathrm{cpx}(\mathrm{cpy}(k - 1000))$, a rank
$\mathrm{cpx}(\mathrm{cpy}(\mathrm{cpy}(k - 1000)))$, and a tag.  The code is
\emph{good} (\isn{rku\_good}) when the template's free variables are below the
arity, the template is well formed at the fixed set \isn{rku\_E}, and every
extension constant in it has a lower rank than $k$.  The antecedent at a slot
list of the arity is the simultaneous substitution of the slots in the
template when the code is good, and $\mathbf 0 = \Sx\,\mathbf 0$ otherwise.
\thmnames{\isn{rku\_E}, \isn{rku\_ar}, \isn{rku\_lv}, \isn{rku\_ante}}{The companion paper uses the same table~\cite[subsection ``One table for all'']{siga-paper}.}
\end{defi}

\begin{thm}[The universal table is a table without self-mention, computable on codes; classical]
\label{thm:app-rimp:rku}
The universal table is a table without self-mention, hence a table, and an
instance of \isn{sri\_tab\_re} with
the arity and the antecedent at the decoded slot list as its code functions.
The three statements are printed at every order package of \isn{sri\_ord};
at the numeral order the universal table is also an instance of
\isn{sri\_tab\_rev} (\isn{rku\_tab\_rev}):
\isastmt{rku-tab-lv}
\isastmt{rku-tab}
\isastmt{rku-tab-re}
\isastmt{rku-tab-rev}
\thmnames{\isn{rku\_tab\_lv}, \isn{rku\_tab}, \isn{rku\_tab\_re}}{}
\end{thm}

\paragraph{Proof of \isn{rku\_tab\_lv}.}  By \isn{sri\_tab\_lvI}
(\cref{thm:app-rimp:tab-lv}); \isn{rku\_tab} is its table part.  At a good
code the antecedent is the
template under the slot substitution $\mathrm{slf}(\vec t)$, which sends $v_i$
to $t_i$ below the length and fixes the other variables
(\isn{rku\_ante\_good}, \isn{rku\_subl\_subf}).
\begin{enumerate}
\item $10 \le k$: every code is at least $1000$.
\item Substitution: at a good code, $T_k\,\mathrm{slf}(\vec t)\,\sigma$ is
  $T_k$ under the composite substitution, which agrees with
  $\mathrm{slf}(\vec t\sigma)$ at every free variable of $T_k$, since these are
  below the arity (\isn{subf\_equivI}).  At a bad code both sides are the
  closed expression $\mathbf 0 = \Sx\,\mathbf 0$.
\item Well-formedness: the template is well formed and the slots are; a bad
  antecedent is an \rga expression.
\item The condition \isn{ante\_lv}: the template's constants have lower
  ranks by the
  good test, and the slots' by hypothesis (\isn{rku\_ok\_subf}); a bad
  antecedent has no constants (\isn{rku\_ok\_bad}).\qed
\end{enumerate}

\noindent
For \isn{rku\_tab\_re} (a structured sketch): membership, arity, rank and
the good test are primitive recursive (\isn{n2pr\_rku\_mem},
\isn{n2pr\_rku\_ar}, \isn{n2pr\_rku\_good}, the lower-rank check by a copy of
the well-formedness encoder with a pass-through parameter,
\isn{rku\_ok\_enc}); the antecedent at the decoded slot list is a primitive
recursive case split with the list substitution \isn{n2pr\_trm\_subl}
(\isn{n2pr\_rku\_ante}).  The code functions are the arity itself and
$(x, y) \mapsto \quo{\isn{rku\_ante}~x~(\mathrm{decode}\,y)}$.

\paragraph{The renaming.}  Fix a table $(E, \mathrm{ar}, \mathrm{lv},
\mathrm{ante})$.  The definitions of this paragraph are made for every
table; the facts that use the condition \isn{ante\_lv} are proved for tables
without self-mention, in the locale \isn{sri\_tab\_lv}, and are marked.
The \emph{template} at $k$ is $\isn{rku\_Tk}~k \ldef
\rmA{k}{[v_0, \ldots, v_{\mathrm{ar}(k)-1}]}$; it is well formed
(condition~(3)), without self-mention its constants have ranks below
$\mathrm{lv}(k)$ (\isn{rku\_Tk\_lv}, from \isn{ante\_lv} at variable slots),
$\rmA{k}{\vec t}$ is the template under $\mathrm{slf}(\vec t)$
(\isn{rku\_Tk\_ante}, condition~(2)), and its free variables are below the
arity (\isn{rku\_Tk\_fresh}: by condition~(2) the template is fixed by the
substitution that keeps the variables below the arity and sends the others to
$\mathbf 0$, and that image has no free variable at or above the arity).  For
a map $f$ on operator codes, $\mathrm{ren}_f$ renames every operator code of
an expression by $f$ (\isn{rku\_ren}).  The code map is defined by recursion
on a fuel $l$ (\isn{rku\_iL}): at fuel $0$ it is the identity; at fuel $l+1$
it is the identity off $E$ and sends $k \in E$ to
\[
1000 + \bigl\langle \quo{\mathrm{ren}_{\mathrm{iL}\,l}(\isn{rku\_Tk}~k)},\
\mathrm{ar}(k),\ \mathrm{lv}(k),\ k \bigr\rangle .
\]
Put $i(k) \ldef \mathrm{iL}\,(\mathrm{lv}(k) + 1)\,k$ (\isn{rku\_i}) and
$\mathrm{rn} \ldef \mathrm{ren}_i$ (\isn{rku\_rn}).

\begin{lem}[The index of a constant in the universal table; classical]
\label{lem:app-rimp:emb}
In \isn{sri\_tab\_lv}, a table without self-mention, for $k \in E$:
(i) $\mathrm{iL}\,l\,k = i(k)$ for every $l > \mathrm{lv}(k)$;
(ii) $i(k) = 1000 + \langle \quo{\mathrm{rn}(\isn{rku\_Tk}~k)},
\mathrm{ar}(k), \mathrm{lv}(k), k\rangle$;
(iii) $i(k)$ is a universal constant with template
$\mathrm{rn}(\isn{rku\_Tk}~k)$, arity $\mathrm{ar}(k)$ and rank
$\mathrm{lv}(k)$, and it is good;
(iv) for $|\vec t| = \mathrm{ar}(k)$,
$\mathrm{rn}(\rmA{k}{\vec t}) = \isn{rku\_ante}~(i(k))~(\mathrm{rn}(\vec
t))$.
\thmnames{\isn{rku\_iL\_stab}, \isn{rku\_i\_eq}, \isn{rku\_i\_E}, \isn{rku\_good\_i}, \isn{rku\_emb\_ante}}{}
\end{lem}

\paragraph{Proof.}
\begin{enumerate}
\item (i), strong induction on $\mathrm{lv}(k)$ (\isn{less\_induct}) with the
  motive ``for every $k \in E$ of rank $n$ and every $l > n$,
  $\mathrm{iL}\,l\,k = i(k)$''.  Renaming depends only on the map's values at
  the constants that occur (\isn{rku\_ren\_cong}); the constants of the
  template have lower ranks (\isn{rku\_Tk\_lv}; this is the use of
  \isn{ante\_lv}), where the hypothesis gives
  $\mathrm{iL}\,m\,j = i(j)$ for every $m \ge \mathrm{lv}(k)$.  So the
  renamed template is the same at fuel $l - 1$ and at fuel $\mathrm{lv}(k)$,
  and the two codes agree.
\item (ii) is the defining equation at fuel $\mathrm{lv}(k) + 1$ with (i) at
  the template's constants.
\item (iii) reads the components off (ii) by \isn{decode\_encode}.  Good:
  renaming keeps free variables (\isn{rku\_ren\_fresh}), sends $\rmW$ to
  well-formedness at \isn{rku\_E} (\isn{rku\_rn\_wftx}, induction on $\rmW$:
  each constant goes to a code $\ge 1000$), and keeps the rank bound, since
  $i$ keeps ranks (\isn{rku\_rn\_ok}).
\item (iv): renaming commutes with substitution (\isn{rku\_ren\_subf}) and
  with $\mathrm{slf}$ pointwise, so $\mathrm{rn}(\rmA{k}{\vec t})$ is the
  renamed template under $\mathrm{slf}(\mathrm{rn}(\vec t))$, which is the
  universal antecedent at the good code $i(k)$ by (iii).\qed
\end{enumerate}

\noindent
Renaming is the identity on \rga's well-formed expressions
(\isn{rku\_rn\_wft}: \rga's operator codes are below $10$, outside $E$).
Injectivity of the renaming is never used.  The lemma uses the condition
\isn{ante\_lv}: the induction of (i) is on the rank and applies its
hypothesis to the constants of the template, which the condition gives
lower ranks.  The extension to tables with self-mention is the open
question stated after \cref{thm:sri-noati}.

\begin{thm}[The universal host simulates every table without self-mention; classical]
\label{thm:app-rimp:sim}
For every table without self-mention (in \isn{sri\_tab\_lv}), with no extra
step: one step of the table's host is one step
of the universal host at the renamed judgment; entailment at the table is
entailment at the universal table after renaming; and a sentence of \rga's
language that the table's host derives from no hypotheses is derived by the
universal host.
\thmnames{\isn{rku\_sim\_step}, \isn{rku\_sim\_ent}, \isn{rku\_sim\_wft}}{}
\end{thm}

\paragraph{Proof.}  Renaming extends to proof lists entrywise
(\isn{rku\_rnP}); it commutes with every syntactic operation the rules use:
application, $\lambda$, the connectives, numerals, single and $\beta$
substitution, lifts, contexts (\isn{rku\_S}); it sends well-formed contexts of
\rga to themselves (\isn{rku\_rnS\_wfc}) and $\rmW$ to well-formedness at the
universal table (\isn{rku\_rn\_wfcW}); it preserves the head step of \rga and
the head step at the signature (\isn{rku\_rn\_hstep}, \isn{rku\_rn\_hstepx},
induction on the head step).
\begin{enumerate}
\item \emph{\rga's 42 rules} (\isn{rku\_sim\_rga}): case analysis on
  \isn{derives}, each case closed by the same rule at the renamed data with
  the commutations above (one uniform tactic for every case).
\item \emph{The rows and number induction} (\isn{rku\_sim\_wrows},
  \isn{rku\_sim\_nind}): the same, with the universal table's rows.
\item \emph{Introduction} (\isn{rku\_xfer\_I}).  A step \isn{sri\_II} at $k$,
  $\vec t$, $b$ from $P$: the renamed list contains $\mathrm{rn}(\Gamma)
  \vdash \mathrm{rn}(t)\,\jnat$ for each slot, and contains
  $\mathrm{rn}(\rmA{k}{\vec t}), \mathrm{rn}(\Gamma) \vdash \mathrm{rn}(b)$,
  whose added hypothesis is $\isn{rku\_ante}~(i(k))~(\mathrm{rn}(\vec t))$ by
  \cref{lem:app-rimp:emb}(iv).  The step's language guard gives the
  universal rule's: renaming sends $\rmW$ to well-formedness at the universal
  table (\isn{rku\_rn\_wftx}), and $\mathrm{rn}(\rmF{k}{\vec t}{b})$ is
  $\rmF{i(k)}{\mathrm{rn}(\vec t)}{\mathrm{rn}(b)}$ (\isn{rku\_rn\_F}).
  The universal rule \isn{sri\_II} at the
  constant $i(k)$, of arity $\mathrm{ar}(k)$, gives
  $\rmF{i(k)}{\mathrm{rn}(\vec t)}{\mathrm{rn}(b)}$, which is
  $\mathrm{rn}(\rmF{k}{\vec t}{b})$.
\item \emph{Elimination} (\isn{rku\_sim\_E}): the renamed premises are the
  renamed former and, by \cref{lem:app-rimp:emb}(iv), the universal
  antecedent at the renamed slots; the language guard transfers as in
  step~3, and the universal rule \isn{sri\_EI} applies.
\item \emph{A step} (\isn{rku\_sim\_step}): the five disjuncts by steps 1
  to~4; the extra step is empty.  The host instance at the given table is
  obtained directly (\isn{rku\_host\_here}), not through soundness.
\item \emph{Valid lists} (\isn{rku\_sim\_valid}): induction on the list,
  with the motive ``if $P$ is valid at the table, $\mathrm{rn}(P)$ is valid
  at the universal table''; the step is step~5.
\item \emph{Entailment} (\isn{rku\_sim\_ent}): a valid list containing the
  judgment renames to a valid list containing the renamed judgment.  At the
  empty context and an \rga sentence $c$, $\mathrm{rn}(c) = c$
  (\isn{rku\_sim\_wft}).\qed
\end{enumerate}

\begin{thm}[One index for every table without self-mention; classical]
\label{thm:app-rimp:uniform}
One fixed non-halting index serves every table without self-mention, with no
extra step; the index
is chosen before the quantifier over tables, and the hypothesis
\isn{sri\_tab\_lv} of the printed statements is the restriction.  The
package parameters \isn{slt} and \isn{sR} are free in the printed
statements: a table without self-mention at any package of \isn{sri\_ord}
is one at the numeral order (\cref{thm:app-rimp:tab-lv}), and the host's
step relation does not read the package.  The universal and its negation are stated at one index in the first
printed statement, the bivalence instance in the second; that one index
serves for all three is argued (by the disjunction property), not stated:
\isastmt{sri-halting-undecided-uniform}
\isastmt{sri-no-ati-uniform}
\isastmt{sri-ati-not-admissible}
\thmnames{\isn{sri\_halting\_undecided\_uniform}, \isn{sri\_no\_ati\_uniform}, \isn{sri\_ati\_not\_admissible}}{}
\end{thm}

\noindent
This is \cref{thm:sri-noati}.

\paragraph{Proof.}
\begin{enumerate}
\item The universal table at the numeral order is an instance of
  \isn{sri\_tab\_rev}
  (\cref{thm:app-rimp:rku}), so \cref{thm:app-rimp:gap-host} at it gives one
  $x \in -\mathrm{diagK}$ at which the universal host derives neither
  $\mathbf A \cdot \mathrm{ofam}(x)$ nor its negation
  (\isn{rku\_halting\_undecided}).  At this $x$ the bivalence instance is not
  derived either, by the disjunction property, as in the proof of
  \isn{rkr\_no\_biv}.  The HOL statements are separate existentials:
  \isn{rku\_no\_biv} states the bivalence fact with its own index, and
  \isn{sri\_no\_ati\_uniform} takes its index from it.
\item Fix such an $x$ and let a table without self-mention be given.  The
  three sentences are \rga
  sentences (\isn{rku\_wft\_ofamA}).  If the table's host with no extra step
  derived one of them from no hypotheses, the simulation
  (\isn{rku\_sim\_wft}) would make the universal host derive it, against
  step~1.
\item \isn{sri\_ati\_not\_admissible} at a table without self-mention: the
  premise of the totality
  induction rule at $\mathrm{ofam}(x)$ is an \rga theorem
  (\isn{ofam\_ati\_premise}), embedded at the table's host
  (\isn{sri\_host.sri\_embed} at \isn{rku\_host\_here}); if the rule were
  admissible, its conclusion at $\Gamma = \emptyset$ would contradict
  step~2 at the bivalence instance.\qed
\end{enumerate}

\noindent
No computability assumption on the table is used: the uniform statements
quantify over every table without self-mention, with no extra step, and only
the universal table is shown to be an
instance of \isn{sri\_tab\_re} and, at the numeral order, of
\isn{sri\_tab\_rev}.  The restriction to tables without
self-mention is that of the renaming (\cref{lem:app-rimp:emb}).  The
instances at the type-layer table, through \isn{grk\_tab\_lv}, are
\isn{grk\_no\_ati} and \isn{grk\_ati\_not\_admissible}:
\isastmt{grk-no-ati}
\isastmt{grk-ati-not-admissible}
\noindent
The separations \isn{grk\_vs\_oga} and \isn{grk\_vs\_ati} add, at the index of
\isn{grk\_no\_ati}, that \oga derives the bivalence instance
(\isn{ofam\_decided}) and that every calculus with the totality induction
rule derives it (\isn{ir\_allTI} at the embedded premise): at one non-halting
index the type-layer host fails to derive a classically true sentence of
\rga's language that \oga and every such calculus derive.  This is no
comparison of strength and no containment.  The second statement is printed
in locale form, with \isn{gcalc\_ati} as its hypothesis.
\isastmt{grk-vs-oga}
\isastmtLoc{grk-vs-ati+1}
\noindent
The universe-free calculus is also read in the universal host
(\isn{rku\_soundT}, \isn{RKU\_Read}): the renaming commutes with the
hypothesis of the relation at every type (\isn{rku\_read\_commute}, through
the templates of \isn{RKT\_Rel}), so the interface \isn{rim\_host\_top} holds
at the universal host with the renamed former \isn{rku\_impU}.  The
statement reads the calculus in the universal host, whose derivability with
no extra step is proved recursively enumerable
(\isn{renp}); it
says nothing about the type-layer host.
\isastmt{rku-soundT}

\subsection{Undecidability}
\label{sec:app-rimp:undec}

\begin{thm}[Derivability is not recursive; classical]
\label{thm:app-rimp:undec}
In \isn{sri\_sound}, that is, at every host sound for the extended certificate
evaluation (with or without an extra step), the diagonal halting set reduces
to derivability from no hypotheses at the negated universal of the halting
family, and the set of numbers whose decoding is derivable from no hypotheses
is not recursive:
\isastmt{rkr-diagK-iff}
\isastmt{rkr-not-recs}
\thmnames{\isn{rkr\_diagK\_iff}, \isn{rkr\_not\_recs}}{}
\end{thm}

\noindent
This is \cref{thm:sri-undec}.  The undecidability proofs use no enumerability
of host derivability: the test theory \isn{RKR\_Check2} checks that
\isn{rkr\_entails\_re}, \isn{rku\_entails\_re} and \isn{renpI} are absent
from their cones.  The halting set's own enumerability facts do lie in them.

\paragraph{Proof of the reduction.}
\begin{enumerate}
\item ($\Rightarrow$) $x \in \mathrm{diagK}$ means that the diagonal
  computation halts: $\mathrm{sfApp}\langle x, x\rangle\, n \ne 0$ for some
  $n$ (\isn{diagK\_def}, \isn{sfdomp\_def}).  \rga refutes the instance at
  $n$ (\isn{rkr\_ofam\_inst\_refute}), and \rga's rule \isn{ir\_not\_allI}
  with $\emptyset \vdash_{\mathrm{RGA}} \num{n}\,\jnat$ derives $\neg(\mathbf A
  \cdot \mathrm{ofam}(x))$; the embedding gives the host's derivation.
\item ($\Leftarrow$) The witness fact \isn{sri\_not\_all\_witness} gives $n$
  with $\emptyset \vdash \neg(\mathrm{ofam}(x) \cdot \num{n})$.  If
  $\mathrm{sfApp}\langle x, x\rangle\, n = 0$, \rga would derive the instance
  (\isn{ofam\_inst\_iff}), the host by the embedding, against
  \isn{sri\_no\_contra}.  So the computation halts at stage $n$.\qed
\end{enumerate}

\paragraph{Proof of non-recursiveness.}  Let $S \ldef \{k \mid \emptyset
\vdash \mathrm{decode}\,k\}$ and suppose $S$ recursive.  The function $g(x)
\ldef \quo{\neg\,\mathrm{ouniv}\,x}$ is primitive recursive
(\isn{n2pr\_trmNegI}, \isn{n2pr\_ouniv\_code}), so $\{x \mid g(x) \in S\}$ is
recursive (\isn{recs\_precomp}).  By \isn{decode\_encode} and the reduction,
that set is $\mathrm{diagK}$, which is not recursive
(\isn{not\_recs\_diagK}).\qed

\begin{cor}[At every table at a valued package, derivability is not recursive; classical]
\label{cor:app-rimp:undec}
At every table at a valued package, the numeral order among them, the host
with no extra step has a set of numbers whose
decoding is derivable from no hypotheses that is not recursive; in
particular at the type-layer table:
\isastmt{sri-noX-not-recs}
\isastmt{grk-not-recs}
\thmnames{\isn{sri\_noX\_not\_recs}, \isn{grk\_not\_recs}}{}
\end{cor}

\noindent
Each is \cref{thm:app-rimp:undec} at \isn{sri\_sound\_noX}.  This proof goes
through the host's soundness.  Non-recursiveness from two hypotheses
only, containing \rga's theorems and never containing an expression
together with its negation, is the subject of the next subsection, which
also instantiates it at the hosts, for the set of codes of their
theorems.

\subsection{Non-recursiveness for sets containing \texorpdfstring{\rga}{RGA}'s theorems and no contradictory pair}
\label{sec:app-rimp:rosser}

This subsection is transcribed in full.  It follows the theory
\isn{RGA\_Rosser\_Sep} of session \isn{RGA}, which imports only \rga's
theory \isn{RGA\_Omega}, and, for the instance at the hosts, the theory
\isn{RKR\_Rosser} of session \isn{GML\_SRI\_RE}.  The RGA paper writes
the same proof up in its subsection ``Theorems Are Not
Recursive''~\cite{rga-paper}.  Every statement is a HOL theorem;
the steps that are derivations in \rga\ say so.  Write $\mathrm{sfApp}$ for the
universal step function and $D_x(s) \ldef \mathrm{sfApp}\langle x,
x\rangle\,s$ for the diagonal computation at $x$ after $s$ steps.  A step value
$0$ means ``not yet halted'' and a step value $r + 1$ means ``halted with
result $r$''; a nonzero step value stays fixed at later stages
(\isn{sfApp\_mono}).

\paragraph{The pair.}  $A \ldef \{x \mid \exists s.\, D_x(s) = 1\}$ (result
$0$; \isn{rsxA}) and $B \ldef \{x \mid \exists s.\, D_x(s) = 2\}$ (result $1$;
\isn{rsxB}).  The two sets are disjoint: for $x \in A$ no stage shows $2$, and
for $x \in B$ no stage shows $1$ (\isn{rsxA\_no2}, \isn{rsxB\_no1}), since at
the later of the two stages both values would stand.

\begin{lem}[The two sets are recursively inseparable; classical]
\label{lem:app-rimp:insep}
No recursive set $C$ satisfies $A \subseteq C$ and $C \cap B = \emptyset$.
\thmnames{\isn{ros\_insep}}{}
\end{lem}

\noindent
\emph{Proof.}  Suppose $C$ is one.  A terminating primitive recursive step
function decides $C$ (\isn{recs\_def}, \isn{spnp\_def}); let $i$ be an index of
it (\isn{n2pr\_iff\_pr2fi}) and $c \ldef \quo{i}$.  By the universal step
function's law \isn{sfApp\_iff\_sfde}, the diagonal computation at $c$ reaches
the step value $1 + b$, where $b$ is $1$ if $c \in C$ and $0$ otherwise
(\isn{encode\_bool\_true}, \isn{encode\_bool\_false}).  If $c \in C$, then $c
\in B$, against $C \cap B = \emptyset$.  If $c \notin C$, then $c \in A
\subseteq C$.  Either way a contradiction.\qed

\paragraph{The search sentence.}  Let $H_x \ldef \mathrm{cmp}(\isn{sfiApp})
\cdot \num{\langle x, x\rangle}$ be the compiled universal step function at the
diagonal pair (\isn{rsxH}), an \rga\ expression whose value at the numeral
$\num{k}$ is $D_x(k)$ (\isn{rsx\_H\_val}, from \isn{cmp\_correct\_num}).  Let
\[
  W_x \ldef \lambda w.\,\lambda n.\; (H_x\,n = \num{1}) \lor
    \neg\bigl((H_x\,n = \num{2}) \lor \neg(w\,w\,(\Sx\,n))\bigr),
  \qquad T_x \ldef (W_x\,W_x) \cdot \mathbf 0
\]
(\isn{rsxW}, \isn{rsxT}; the connectives are \rga's strong Kleene ones).  The
sentence $T_x$ is well formed (\isn{rsx\_wft\_T}) and closed
(\isn{rsx\_closed\_T}).  Self-application unfolds one stage: $(W_x\,W_x)\cdot\num{k}$
evaluates to whatever the body evaluates to at $n = \num{k}$ with $w = W_x$
(\isn{rsx\_hev\_WW}, \isn{rsx\_app}).

\begin{lem}[The search term; classical]
\label{lem:app-rimp:search}
\begin{enumerate}
\item If no stage of $D_x$ shows $2$ and $D_x(k + d) = 1$, then
  $(W_x\,W_x)\cdot\num{k}$ evaluates to True in \rga's evaluation semantics.
\item If no stage of $D_x$ shows $1$ and $D_x(k + d) = 2$, then
  $(W_x\,W_x)\cdot\num{k}$ evaluates to False.
\end{enumerate}
\thmnames{\isn{rsx\_true}, \isn{rsx\_false}}{}
\end{lem}

\noindent
\emph{Proof.}  Induction on $d$, for every $k$.  The equations $H_x\,\num{k} =
\num{j}$ evaluate to the truth value of $D_x(k) = j$ (\isn{rsx\_eq\_val}).
(1) If $D_x(k) = 1$, the first disjunct is True (\isn{osr\_orT1}); this covers
$d = 0$.  Otherwise both equations are False ($D_x(k)$ is neither $1$ nor $2$),
the recursive call at $\num{k+1}$ is True by the induction hypothesis, so its
negation is False, the inner disjunction is False (\isn{osr\_orF}), its
negation True (\isn{osr\_notT}), and the outer disjunction True
(\isn{osr\_orT2}).  (2) The first equation is False at every stage.  If $D_x(k)
= 2$, the inner disjunction is True, so its negation is False and the whole
body is False.  Otherwise the recursive call is False by the induction
hypothesis, its negation True, the inner disjunction True, its negation False,
and the body False.\qed

\begin{lem}[The search sentence is derived on one set and refuted on the other; classical, the conclusions derivations in \rga]
\label{lem:app-rimp:rsxT}
If $x \in A$ then $\emptyset \vdash_{\rga} T_x$; if $x \in B$ then $\emptyset
\vdash_{\rga} \neg T_x$.
\thmnames{\isn{rsx\_T\_A}, \isn{rsx\_T\_B}}{}
\end{lem}

\noindent
\emph{Proof.}  For $x \in A$: \isn{rsxA\_no2} and \cref{lem:app-rimp:search}(1)
at $k = 0$ give an evaluation of $T_x$ to True, and \rga's open completeness
for its evaluation, \isn{rga\_open\_iff} ($\emptyset \vdash_{\rga} c$ exactly
when $c$ evaluates to True, for well-formed $c$), gives the derivation.  For $x
\in B$: \isn{rsxB\_no1} and \cref{lem:app-rimp:search}(2) give an evaluation of
$T_x$ to False, so $\neg T_x$ evaluates to True (\isn{osr\_notT}), and
\isn{rga\_open\_iff} again.\qed

\begin{thm}[Non-recursiveness for sets containing \rga's theorems and no contradictory pair; classical]
\label{thm:app-rimp:rosser}
With $A$, $B$ and $T_x$ as above:
\begin{enumerate}
\item Let $S$ be a set of numbers that contains $\quo{T_x}$ for every $x \in
  A$ and $\quo{\neg T_x}$ for every $x \in B$, and contains no pair $\quo{c}$,
  $\quo{\neg c}$ for any expression $c$.  Then $S$ is not recursive.
\item If a predicate $\mathit{Ent}$ on expressions holds of every $c$ with $\emptyset
  \vdash_{\rga} c$ and of no pair $c$, $\neg c$, then $\{\quo{c} \mid
  \mathit{Ent}(c)\}$ is not recursive.
\item $\{\quo{c} \mid \emptyset \vdash_{\rga} c\}$ is not recursive.
\end{enumerate}
\isastmt{rga-rosser-nonrec}
\isastmt{rga-rosser-nonrec-ent}
\isastmt{rga-thm-nonrec}
\thmnames{\isn{rga.rga\_rosser\_nonrec}, \isn{rga.rga\_rosser\_nonrec\_ent}, \isn{rga.rga\_thm\_nonrec}}{}
\end{thm}

\noindent
This is \cref{thm:rga-rosser}.

\paragraph{Proof.}
\begin{enumerate}
\item The map $x \mapsto \quo{T_x}$ is primitive recursive
  (\isn{n2pr\_rsxT\_code}, by the code builders of the term's constructors).
  If $S$ were recursive, so would be $C \ldef \{x \mid \quo{T_x} \in S\}$
  (\isn{recs\_precomp}).  $C$ contains $A$ by the first hypothesis.  For $x \in
  B$, $\quo{\neg T_x} \in S$, so $\quo{T_x} \notin S$ by the third, and $C \cap
  B = \emptyset$.  \Cref{lem:app-rimp:insep} is contradicted.  No fact about
  \rga's derivability enters this step.
\item Apply~(1) to $S = \{\quo{c} \mid \mathit{Ent}(c)\}$.  The first two
  hypotheses follow from \cref{lem:app-rimp:rsxT} and the containment of
  \rga's theorems; the third from the hypothesis on $\mathit{Ent}$ and the
  injectivity of the coding (\isn{encode\_trm\_inj}).
\item Apply~(2) to $\mathit{Ent}(c) \ldef (\emptyset \vdash_{\rga} c)$; the
  second hypothesis is \rga's consistency (\isn{rga\_consistent}).\qed
\end{enumerate}

\noindent
For a set of sentences, as in part~1 of \cref{thm:rga-rosser}, the first two
hypotheses of~(1) use only the sentences $T_x$ and $\neg T_x$ that
\cref{lem:app-rimp:rsxT} derives.  The proof uses no soundness of $S$ or of
$\mathit{Ent}$, no witness property and no enumerability; \rga's own soundness
and completeness enter through \isn{rga\_open\_iff}, and part~3 also through
\isn{rga\_consistent}.  The test theory \isn{RGA\_Rosser\_Check} checks these
dependencies at build time: no oracle; \isn{ros\_insep} uses
\isn{sfApp\_iff\_sfde} and none of \isn{rga\_open\_iff}, \isn{rga\_consistent},
\isn{rga\_sound}; the derivations of \cref{lem:app-rimp:rsxT} and part~2 use
\isn{rga\_open\_iff} and none of \isn{rga\_consistent},
\isn{rga\_not\_all\_witness}, \isn{rga\_entails\_re}, \isn{renp\_ouniv},
\isn{rga\_omega\_sound}; part~1 uses none of these and not
\isn{rga\_open\_iff}; part~3 uses \isn{rga\_consistent} and avoids the witness
and enumerability facts; three live controls confirm that the tests fire.

\begin{cor}[The schema at the hosts; classical]
\label{cor:app-rimp:rosser-hosts}
In every host sound for the extended certificate evaluation (the locale
\isn{sri\_sound}, printed here in locale form), the set $\{\quo{c} \mid
\emptyset \vdash c\}$ of codes of the host's theorems from no hypotheses is not
recursive; hence also at every table at a valued package, with no extra step
(\isn{sri\_noX\_rosser\_not\_recs}), at the universal table
(\isn{rku\_rosser\_not\_recs}) and at the type-layer table:
\isastmtLoc{rkr-rosser-not-recs+1}
\isastmt{sri-noX-rosser-not-recs}
\isastmt{rku-rosser-not-recs}
\isastmt{grk-rosser-not-recs}
\thmnames{\isn{rkr\_rosser\_not\_recs}, \isn{grk\_rosser\_not\_recs}}{}
\end{cor}

\noindent
This is \cref{thm:sri-rosser}.

\paragraph{Proof.}
\begin{enumerate}
\item Apply part~2 of \cref{thm:app-rimp:rosser} (\isn{rga\_rosser\_nonrec\_ent})
  at $\mathit{Ent}(c) \ldef (\emptyset \vdash c)$, derivability in the host.
\item The first hypothesis: if $\emptyset \vdash_{\rga} c$ then $\emptyset
  \vdash c$, since every \rga\ derivation is a host derivation
  (\isn{sri\_embed}, in the host locale, at every set of hypotheses).
\item The second hypothesis: the host never derives both $c$ and $\neg c$ from
  no hypotheses (\isn{sri\_no\_contra}, from the host's soundness).
\item The instances: \isn{sri\_sound\_noX} gives the soundness locale at every
  table at a valued package with no extra step, and \isn{rku\_tab} and \isn{grk\_tab} give the
  universal and the type-layer tables.\qed
\end{enumerate}

\noindent
The proof uses no enumerability of host derivability, no witness fact of the
host (the route of \cref{thm:app-rimp:undec} uses \isn{sri\_not\_all\_witness})
and no reduction from the halting family.  The set here leaves out the numbers
that are no code of an expression, while the set of
\cref{cor:app-rimp:undec} is the set of numbers whose decoding is derivable;
the two differ only on numbers that are no code, and either statement gives the
other once the set of codes of expressions is known to be recursive, which is
not mechanized.  So the corollary is a second proof, by a different route, of
the same non-recursiveness in its code form.  The theory \isn{RKR\_Rosser}
checks at build time that no oracle enters these four statements; no test
theory checks their cones further.

\subsection{The direct route (structured sketch)}
\label{sec:app-rimp:direct}

\begin{thm}[The type-layer table is computable on codes; classical]
\label{thm:app-rimp:direct}
The type-layer table, unchanged, is a second instance of \isn{sri\_tab\_re},
at every order package of \isn{sri\_ord}, and at the numeral order of
\isn{sri\_tab\_rev} (\isn{grk\_tab\_rev}).
Hence the derivability of the type-layer host with no extra step is
recursively enumerable (\isn{renp}) and not
recursive.
\isastmt{grk-tab-re}
\isastmt{n2pr-grk-der}
\isastmt{grk-entails-re}
\isastmt{grk-re-not-recs}
\thmnames{\isn{grk\_tab\_re}, \isn{grk\_entails\_re}, \isn{grk\_re\_not\_recs}}{}
\end{thm}

\noindent
This is \cref{thm:grk-re}.
The route is eight theories, one of them generated (\isn{RKG\_Dec}, by
\isn{tools/gen\_dec.py}); this unit is a structured sketch.  The code
functions are
\[
\mathrm{arC}(x) \ldef 3 + \mathrm{cpy}(x - 1000) \ \ (x \ge 1000), \qquad
\mathrm{anteC}(x, y) \ldef \bigl\ulcorner \mathrm{HT}(\mathrm{iT}(\mathrm{cpx}(x
- 1000)))\,\mathrm{Lk}(\mathrm{decode}\,y) \bigr\urcorner
\]
(\isn{grk\_arC}, \isn{grk\_anteC}), where $\mathrm{Lk}(\vec t)$ is the
substitution of total lookup in the slot list (\isn{cmLk}), $\mathrm{iT}$
reads a raw type code as an embedded code, and $\mathrm{HT}$ computes the
hypothesis template.  The three obligations of the locale:
\begin{enumerate}
\item \emph{Membership, by a round-trip test.}  The decoder of the numbering
  also accepts codes that are not encodings, at nullary tags (it ignores a
  datum there), so ``the decoder succeeds'' over-approximates the range of
  the numbering.  The test reads the datum, converts it back, and compares:
  $k \ge 1000$ and the back-conversion of the reading of $\mathrm{cpx}(k -
  1000)$ returns $\mathrm{cpx}(k - 1000)$ (\isn{rkg\_canonT\_iff}: $m$ passes
  exactly when it is the code of a type; \isn{rkg\_grk\_E\_iff}).  The reading
  $\mathrm{iT}$ (\isn{rkg\_iT}, generated) has the shape of that decoder
  without options, every recursive call at a component of the code, so it is
  a course-of-values recursion on raw numbers (\isn{rkg\_cov}) and primitive
  recursive; on the codes of types it gives the embedding (\isn{rkg\_iT\_enc}).
  The back-conversion \isn{rkg\_back} is a structural recursion on term codes
  (\isn{rkg\_trm\_rec\_pr}).  Hence \isn{n2pr\_grk\_mem}.
\item \emph{The arity}: read off the key (\isn{n2pr\_grk\_arC},
  \isn{grk\_arC\_ar}).
\item \emph{The antecedent on its domain} (\isn{grk\_anteC\_ante}), worked:
  for $k = \isn{grk\_enc}(D, n)$ and a slot list of length $3 + n$,
  $\mathrm{cpx}(k - 1000)$ is the code of $D$, the reading gives the embedded
  code of $D$ (\isn{rkg\_iT\_enc}), $\mathrm{HT}$ at the embedded code is the
  hypothesis template of $D$ (\isn{rkg\_HT\_eT}), and the antecedent is that
  template under the total lookup (\isn{rkt\_grk\_ante\_tmpl}).
  \isn{n2pr\_grk\_anteC} composes the primitive recursive pieces.
\end{enumerate}
The devices behind steps~1 and~3:
\begin{enumerate}
\item \emph{The embedding of the type syntax into term codes}
  (\isn{RKG\_Emb}: \isn{rkg\_eT}, \isn{rkg\_eO}): types and objects become
  expressions with operator codes $\langle\mathrm{tag}, \mathrm{datum}\rangle$
  and binder nodes for the bound variables; it is injective
  (\isn{rkg\_e\_inj}), its free variables are the term-free variables
  (\isn{rkg\_e\_free}), and renaming is substitution of variables
  (\isn{rkg\_e\_ren}).  So structural recursion on term codes is available on
  types.
\item \emph{The template device} (\isn{RKT\_Cc}, \isn{RKT\_Rel}).  The
  compiler recurses with a function parameter that matters only at the
  top-level variable leaves and the capture lists, so the compiled code at
  every parameter is a fixed, parameter-free template under a numeral
  substitution (\isn{rkt\_ccode\_cc}), and the compositional code is a
  template under the total lookup (\isn{rkt\_gmkC\_tmpl}).  The relation, the
  matrix and the hypothesis at the identity closing are, at every type and
  every environment, a fixed template under the substitution that puts the
  parameters at the template's first variables and the environment after them
  by the total lookup (\isn{rkt\_per\_tmpl}, \isn{rkt\_mat\_tmpl},
  \isn{rkt\_hyp\_tmpl}).
\item \emph{The templates as primitive recursive functions of the embedded
  code} (\isn{RKG\_Obj}, \isn{RKG\_Typ}): \isn{rkg\_TT\_eO}, \isn{rkg\_gT\_eO},
  \isn{rkg\_RT\_eT}, \isn{rkg\_MT\_eT}, \isn{rkg\_HT\_eT}, each fixed
  substitution of the templates written as a list substitution with a lift or
  an unlift where the environment is extended.  The product clause reads the
  former at its domain: \isn{rkg\_Hd\_eT} identifies a function of the
  embedded code with $\isn{grk\_imp}~(\isn{rim\_Dc}~A)~v_2~v_1~v_0~\ldots$,
  through the slot list as a filter of term-free variables (\isn{rkg\_U\_eT}),
  the renumbering as a list substitution (\isn{rkg\_ren\_eT}) and the key
  through the back-conversion (\isn{rkg\_key\_eT}); \isn{n2pr\_rkg\_Hd} shows
  it primitive recursive.
\end{enumerate}
In the qualified forms: membership in the constant set is proved primitive
recursive at every number; arity and antecedent agree on their domain with
proved primitive recursive code functions; the raw reader, the
back-conversion, and the code-level former and templates are proved primitive
recursive on all codes and equal to the embedding, former and templates at
codes that encode a datum and at embedded codes.  Then \isn{n2pr\_grk\_der} and
\isn{grk\_entails\_re} are \cref{thm:app-rimp:re} at \isn{grk\_tab\_re}, and
\isn{grk\_re\_not\_recs} adds \isn{grk\_not\_recs}.  The test theory
\isn{RKR\_Check2} checks that the cone of \isn{grk\_entails\_re} contains
neither the simulation \isn{rku\_sim\_ent} nor the universal table's
\isn{rku\_tab\_re}, and none of the listed soundness facts
(\isn{sri\_prf\_sound}, \isn{sri\_sound\_noX}, \isn{grk\_sound},
\isn{sri\_no\_contra}, \isn{sri\_not\_all\_witness}, \isn{cert\_sem\_gap}).  The rank function
\isn{grk\_lv} is expected to be primitive recursive (a prediction, not proved);
the proof does not use it.  Nothing here concerns the decidability of type checking or
of the evaluation.

\clearpage
\section{Universes: Proofs}
\label{sec:app-univ}

This appendix gives the proofs behind \cref{sec:univ} and
\cref{sec:tsets:tower}: the wrapper of the levels, relativization and
the axioms of \zfc\ inside a universe (replacement worked in full),
universes of a structure as Tarski models, the non-derivability at
level~$0$, the consistency sentence at a level, and the reduction of
the type calculus with indexed universes to a level.  The vocabulary
is that of the preamble to the proof appendices
(\cref{sec:app-proofs}) and of Appendix~\ref{sec:app-sets}.  Three
units are structured sketches in the sense of that preamble and are
marked so, and so is the part of the unit on the axioms inside a
universe that treats the axioms other than replacement.  Throughout, $\vdash$ is the entailment of a calculus that
satisfies the locale named in the unit, a \emph{context} is
well formed ($\isn{wfcW}\;W$), and an \emph{extension} $\Delta'$ of a
context $\Delta$ is a well-formed context that derives everything
$\Delta$ derives; the interface's rules for binders are stated at
extensions, as in Appendix~\ref{sec:app-sets}.

\subsection{The levels}
\label{sec:app-univ:levels}

\begin{thm}[Level~$0$ is the set calculus, and the levels are monotone; classical]
The statements of \cref{thm:univ-wrap}.
\isastmt{gtg-zero-eq}
\isastmt{gtg-of-gzf}
\isastmt{gtg-mono}
\thmnames{\isn{gtg\_zero\_eq}, \isn{gtg\_of\_gzf}, \isn{gtg\_mono}}{}
\end{thm}

\paragraph{The shift} (\isn{GTG\_Shift}).  For an entailment
$\mathit{ent}$ and a finite set $\mathit{Ax}$ of formulas, the
\emph{shift} is $\isn{gtg\_sh}\;\mathit{Ax}\;\mathit{ent}\;\Gamma\;c
\iff \mathit{ent}\;(\mathit{Ax} \cup \Gamma)\;c$, and
$\isn{gtg\_cl}\;W\;\mathit{Ax}$ says that every member of $\mathit{Ax}$
is closed and well formed.  The level's entailment is the shift of the
set calculus's by the level's axiom set (\isn{gtg\_ent\_def},
\isn{gtg\_ent\_iff}), and the axiom sets are closed and well formed
(\isn{gtg\_cl\_ax}, from \isn{gtg\_closed\_Tz}, \isn{gtg\_W\_Tz},
\isn{gtg\_closed\_Az}, \isn{gtg\_W\_Az}; closedness comes from purity:
a pure formula below $0$ has no free variable, \isn{gtg\_pure0\_closed}).

\paragraph{Proof.}
\begin{enumerate}
\item \emph{Level~$0$} (\isn{gtg\_zero\_eq}).  The axiom set is empty,
  and the union of the empty set with $\Gamma$ is $\Gamma$.  The two
  relations are equal by extensionality of functions.
\item \emph{The embedding} (\isn{gtg\_of\_gzf}).  Weakening of the set
  calculus to a superset of the context (\isn{gtg\_gzf\_union\_wk},
  from \isn{ir\_weaken\_sub}; the set calculus asks no well-formedness
  of a context for weakening).
\item \emph{The packages} (\isn{gtg\_gcalc\_sig}, \ldots,
  \isn{gtg\_gzfW}).  Each is an instance of a shift lemma: if
  $\mathit{ent}$ satisfies a rule locale and $\isn{gtg\_cl}\;W\;
  \mathit{Ax}$, the shift satisfies the locale at the same signature
  (\isn{gtg\_sh\_gcalc\_sig} and one lemma per package).  A rule whose
  premises and conclusion are at one context is the same rule at the
  context $\mathit{Ax} \cup \Gamma$.  The rules that change the
  context are four kinds, and closedness of the axioms handles each:
  a rule that adds a hypothesis $h$ (hypothesis, weakening, cut,
  disjunction elimination) uses $\mathit{Ax} \cup (h \triangleright
  \Gamma) = h \triangleright (\mathit{Ax} \cup \Gamma)$
  (\isn{gtg\_cl\_ins}); the substitution rule uses that a substitution
  fixes a closed formula, so it maps $\mathit{Ax} \cup \Gamma$ to
  $\mathit{Ax}$ together with the image of $\Gamma$
  (\isn{gtg\_cl\_sub1}, \isn{gtg\_cl\_wfc}); the rules with an
  eigenvariable condition (number induction in both forms,
  $\in$-induction at every body) use that a closed formula has no
  free variable, so a variable fresh for $\Gamma$ is fresh for
  $\mathit{Ax} \cup \Gamma$ (\isn{gtg\_cl\_free}); and the quantifier
  rules, which lift the context under a binder, use that lifting fixes
  a closed formula (\isn{gtg\_cl\_lift}).
\item \emph{The axioms of a lower level} (\isn{gtg\_ax\_lower}).  If
  $\ell \le \ell'$, the set calculus at any tag set derives each axiom
  of $\ell$ from the axiom set of $\ell'$ together with any $\Gamma$.
  The cases: a chain sentence from a longer one (\isn{gtg\_T\_mono});
  a chain sentence from the universe axiom (\isn{gtg\_A\_T}); the
  universe axiom from itself.  \isn{gtg\_T\_mono} eliminates the
  outer existential of $\Ch{k+1}$ at an extension with a set $u$ and
  $Q_k(u)$, shortens the chain by \isn{gtg\_Q\_mono} (an induction on
  the target length $j$, generalizing the context and $u$: the
  universe conjunct is kept, and the inner existential is eliminated
  and reintroduced around the induction hypothesis), and reintroduces
  the existential.  \isn{gtg\_A\_T} instantiates the universe axiom at
  the empty set to obtain one universe, and \isn{gtg\_A\_Q} extends a
  universe $u$ to a chain of any length above it by induction on the
  length, instantiating the universe axiom at $u$ at each step.  These
  derivations use the existential rules of the interface
  (\isn{gml\_exE}, \isn{gml\_exI}), conjunction, and the elimination of
  the set quantifier, and no tag.
\item \emph{Monotonicity} (\isn{gtg\_mono}).  Given a derivation from
  $\mathit{ax}(\ell) \cup \Gamma$ at $\mathit{gp}$, monotonicity of the
  set calculus in the tag set (\cref{thm:gzf-mono}) gives one at
  $\mathit{gq}$; weakening adds $\mathit{ax}(\ell')$; and cutting the
  finite set $\mathit{ax}(\ell)$, each member of which is derivable
  from $\mathit{ax}(\ell') \cup \Gamma$ by step 4, leaves a derivation
  from $\mathit{ax}(\ell') \cup \Gamma$ (\isn{gtg\_gzf\_cut\_fset}, an
  induction on the finite set with one cut per member).
\end{enumerate}

\subsection{Inside a universe}
\label{sec:app-univ:inside}

The unit is stated over the locale \isn{gml\_pib}: the core of the set
interface with extensionality, the empty set, pairing, union, power
set, separation, replacement, the bounded rule and conversion.
Foundation uses in addition $\in$-induction at decided bodies
(\isn{gtg\_pibF}), and choice the choice package (\isn{gtg\_pibCh}).
No locale of this unit contains set-level totality, the infinity
package or $\in$-induction at every body.

\subsubsection{Relativization and decidedness}

\paragraph{Definitions} (\isn{GTG\_RelSyn}, \isn{GTG\_RelDec}).  The
relativization $\isn{gtg\_rz}\;k\;\varphi$ is defined by recursion on
the source formula: atoms, negation and disjunction are relativized
componentwise, and
\[
  \isn{gtg\_rz}\;k\;(\forall\psi) \;=\; \forall\,\bigl(\neg(v_0 \in
  v_{k+1}) \lor \isn{gtg\_rz}\;(k+1)\;\psi\bigr),
\]
so that under each binder the bounding variable is the same set.
In the printed definition the source syntax is unfolded:
\isn{trmOpr}~$c\;\mathit{nb}\;\mathit{ts}$ is the node with operator
code $c$, $\mathit{nb}$ binders and kids $\mathit{ts}$; the operator
$11$ with one binder is the source quantifier and the relation $10$ is
source membership.
\isastmt{gtg-rz}
A source formula is \emph{bounded} (\isn{gtg\_zd0}) when it is built
from atoms between variables by negation, disjunction and quantifiers
of the guarded shape $\forall\,(\neg(v_0 \in v_{j+1}) \lor \psi)$.
The relativization of a well-formed formula is bounded
(\isn{gtg\_rz\_zd0}).  The translation of a guarded quantifier is
literally the interface's bounded universal, $\trz(\forall\,(\neg(v_0
\in v_{j+1}) \lor \psi)) = \isn{gml\_pB}\;v_j\;(\trz(\psi))$
(\isn{gtg\_tr\_ball}).  For an environment $\sigma$ of expressions and
an index $K$, the \emph{relativized formula at $\sigma$} is
$\isn{gtg\_R}\;K\;\sigma\;\varphi = \sigma(\trz(\isn{gtg\_rz}\;K\;
\varphi))$; the bound is the entry $\sigma(K)$.  It commutes with the
connectives, and at a quantifier $\isn{gtg\_R}\;K\;\sigma\;(\forall
\psi)$ is the bounded universal over $\sigma(K)$ of the body
$\isn{gtg\_R}\;(K+1)\;(x :: \sigma)\;\psi$ at the bound variable $x$.
From this come the rules used below, each a derived rule of
\isn{gml\_pib}: \isn{gtg\_R\_allI} (to derive $\isn{gtg\_R}\;K\;\sigma\;
(\forall\psi)$, derive the body at every extension and every set $x$
that the extension derives to be a member of $\sigma(K)$),
\isn{gtg\_R\_allE}, and for the existential \isn{gtg\_R\_exI} and
\isn{gtg\_R\_exE}; renaming laws that move a relativized formula along
the openers of the two schemas (\isn{gtg\_R\_zopen2},
\isn{gtg\_R\_gzth}, \isn{gtg\_R\_sw}); and Leibniz's law at the first
two entries of the environment (\isn{gtg\_R\_leib1}).

\begin{thm}[Relativized formulas are decided; classical, a derived rule]
This is \cref{thm:univ-dec}.
\isastmtLoc{gtg-rz-dec+1}
\thmnames{\isn{gtg\_rz\_dec}}{}
\end{thm}

\paragraph{Proof.}
By \isn{gtg\_rz\_zd0} it suffices to show that the translation of a
bounded formula is decided at an environment that sends its free
variables to sets (\isn{gtg\_zd0\_dec}).  Induction on the derivation
of boundedness, generalizing the context and the environment.
Membership and equality atoms between sets are decided by the core
(\isn{gs\_memTI}, \isn{gs\_eqTI}).  Negation and disjunction preserve
decidedness (\isn{ir\_negTI}, \isn{ir\_orTI}).  For a guarded
quantifier, the translation is a bounded universal over the set
$\sigma(j)$; the bounded rule (\isn{gml\_pB\_B}, the interface's
\isn{gs\_bati}) decides it from the decidedness of the body at every
extension and every member $x$ of the bound, and the induction
hypothesis at the environment $x :: \sigma$ supplies that, since a
member of a set is a set.  No rule of set-level totality occurs: the
locale has none.

The form at a total environment, \isn{gtg\_R\_dec}, is the same fact
for $\isn{gtg\_R}\;K\;\sigma\;\varphi$ when every $\sigma(i)$ is a
set.  The absoluteness fact \isn{gtg\_zd0\_abs4} is proved by the same
induction with a four-part motive, the two formulas and their
negations interderivable; at a guarded quantifier the direction from
the relativized form to the plain one uses the transitivity of the
bounding set.

\subsubsection{Replacement inside a universe}

\begin{thm}[Replacement relativized to a universe; classical, a derived rule, each conclusion a derivation in every calculus of the locale]
For every well-formed source formula $\varphi$, every context
$\Delta$, every environment $\sigma$ of sets and every index $K$ with
$\sigma(K) = U$ and $\Delta \vdash \Unv(U)$: $\Delta$ derives the
relativization to $U$ of the replacement axiom at $\varphi$.
\isastmtLoc{gtg-rel-rep+1}
\thmnames{\isn{gtg\_rel\_rep}, in the locale \isn{gml\_pib}}{}
\end{thm}

This is the replacement case of \cref{thm:univ-zfc}.  The replacement
axiom of the source at $\varphi(x, y)$, with further variables as
parameters, is (\isn{gtg\_rep\_shape})
\[
  \forall A.\;\Bigl(\forall x\,y\,z.\;(x \in A \land \varphi(x,y) \land
  \varphi(x,z)) \limp y = z\Bigr) \;\limp\; \exists B.\;\forall w.\;
  \bigl(w \in B \liff \exists x.\,(x \in A \land \varphi(x,w))\bigr).
\]
Write $\varphi^U(x, y)$ for the relativized formula
$\isn{gtg\_R}\;(K+2)\;(x :: y :: \sigma)\;\varphi$.  From $\Unv(U)$
the proof uses that $U$ is a set, transitive (\isn{gml\_c\_tr}),
closed under pairing, including Kuratowski pairs $\langle x, y\rangle$
(\isn{gml\_c\_kp}), closed under power set (\isn{gml\_c\_pow}), and
the replacement clause.  The clause of the universe formula reads: for
every member $A'$ of $U$ and every set $F$, if $F$ is total on $A'$
with values in $U$ (\isn{gml\_tot2}), functional (\isn{gml\_fnc}), and
has its domain in $A'$ (\isn{gml\_dom}), then some member $r$ of $U$
is the range of $F$ on $A'$ (\isn{gml\_rng}).

\paragraph{Proof.}
\begin{enumerate}
\item \emph{Open the axiom.}  By \isn{gtg\_R\_allI}, fix an extension
  $\Delta_1$ and a set $A$ with $\Delta_1 \vdash A \smem U$.  The
  relativized antecedent $\mathit{Fun}^U(A)$ is decided
  (\isn{gtg\_R\_dec}); here an implication is
  introduced at a formula with quantifiers, and decidedness comes from
  the bounded rule.  By the restricted deduction rule
  (\isn{gml\_impI}) fix an extension $\Delta_2$ that derives
  $\mathit{Fun}^U(A)$.
\item \emph{Functionality} (\texttt{Hf}).  At every extension of
  $\Delta_2$ and all sets $x, y, z$ that are members of $U$ with $x
  \smem A$, $\varphi^U(x, y)$ and $\varphi^U(x, z)$: three
  eliminations of the relativized universal (\isn{gtg\_R\_allE}), the
  renaming law \isn{gtg\_R\_zopen2}, and modus ponens give $y \seq z$.
\item \emph{The domain part.}  Let $A' = \ssep(A, \lambda x.\,\exists
  y \in U.\,\varphi^U(x, y))$.  Its body is a relativized formula,
  the relativization of the source formula \isn{gtg\_repD}~$\varphi$,
  hence decided at every member of $A$ by \isn{gtg\_R\_dec}; that is
  the guard of the separation former (\isn{gml\_sepS}).  Two derived
  rules read membership in $A'$ (\texttt{A'I}, \texttt{A'E}, from
  \isn{gml\_sepI} and \isn{gml\_sepD} with \isn{gtg\_R\_exI} and
  \isn{gtg\_R\_exE}): a member $x$ of $A$ with a $y \smem U$ and
  $\varphi^U(x, y)$ is a member of $A'$, and conversely.  $A'$ is a
  subset of $A$, so $A' \smem \spow(A)$ (\isn{gs\_pow\_memI}), and
  $\spow(A) \smem U$ by closure under power set, so $A' \smem U$ by
  transitivity.
\item \emph{The graph.}  Let $F = \ssep(U, \lambda p.\,\exists x \in
  U.\,\exists y \in U.\,(x \smem A \land p = \langle x, y\rangle \land
  \varphi^U(x, y)))$, where ``$p = \langle x, y\rangle$'' is the
  bounded source formula \isn{gtg\_cPr} that says $p$ is the Kuratowski
  pair of $x$ and $y$.  The body is the relativization of the source
  formula \isn{gtg\_repG}~$\varphi$, decided at every member of $U$,
  so $F$ is a set.  The relativized pair test agrees with the plain
  one (\isn{gml\_uPr}) because $U$ is transitive and contains $p$, $x$
  and $y$: that is bounded absoluteness, \isn{gtg\_R\_cPr} from
  \isn{gtg\_zd0\_abs}.  Two derived rules read membership in $F$
  (\texttt{FI}, \texttt{FE}): for members $x, y$ of $U$ with $x \smem
  A$ and $\varphi^U(x, y)$, the pair $\langle x, y\rangle$ is a member
  of $U$ and of $F$; and a member $p$ of $F$ is, at an extension,
  equal to $\langle x, y\rangle$ for such $x$ and $y$
  (\isn{gml\_uPr\_D}).
\item \emph{The value of the graph at a pair} (\texttt{val}).  If $p
  \smem F$ and $p$ is the pair of $i$ and $v$, then $i \smem A$ and
  $\varphi^U(i, v)$: by \texttt{FE}, $p = \langle x, y\rangle$ with $x
  \smem A$ and $\varphi^U(x, y)$; injectivity of Kuratowski pairs
  (\isn{gml\_kp\_inj1}, \isn{gml\_kp\_inj2}) gives $x \seq i$ and $y
  \seq v$; and Leibniz's law at the first two entries of the
  environment (\isn{gtg\_R\_leib1} and its twin) moves $\varphi^U$
  from $(x, y)$ to $(i, v)$.
\item \emph{The three conditions of the clause.}  \emph{Total}: for $i
  \smem A'$, \texttt{A'E} gives a $y \smem U$ with $\varphi^U(i, y)$,
  and \texttt{FI} puts $\langle i, y\rangle$ in $F$, with $i \smem U$
  by transitivity from $A \smem U$.  \emph{Functional}: if $F$ has
  pairs with first component $i$ and second components $v$ and $v'$,
  step 5 gives $i \smem A$, $\varphi^U(i, v)$ and $\varphi^U(i, v')$,
  and step 2 gives $v \seq v'$; the implication is introduced at its
  antecedent, which is decided because it is built from memberships
  and pair tests between sets.  \emph{Domain}: a member $p$ of $F$ is
  $\langle x, y\rangle$ with $x \smem A$, $y \smem U$ and $\varphi^U(x,
  y)$, so $x \smem A'$ by \texttt{A'I}.
\item \emph{The clause.}  The universe formula's replacement clause at
  the member $A'$ of $U$ (bounded elimination), instantiated at the
  set $F$ (elimination of the set quantifier), and modus ponens with
  the three conditions give $\exists r \in U.\;\isn{gml\_rng}\;r\;F\;
  A'\;U$.
\item \emph{The image.}  Eliminate that existential at an extension
  $\Delta_3$ with a set $r \smem U$.  The range formula says two
  things: every member $w$ of $r$ is the second component of a pair of
  $F$ with first component in $A'$, and every such second component
  that is a member of $U$ is a member of $r$.  Introduce the
  relativized existential of the conclusion at $B = r$
  (\isn{gtg\_R\_exI}), and derive the relativized biconditional at
  every $w \smem U$.  Left to right: $w \smem r$ gives a pair $\langle
  x, w\rangle$ of $F$, step 5 gives $x \smem A$ and $\varphi^U(x, w)$,
  and $x \smem U$ by transitivity, so the relativized existential over
  $x$ holds.  Right to left: from an $x \smem U$ with $x \smem A$ and
  $\varphi^U(x, w)$, \texttt{A'I} gives $x \smem A'$ and \texttt{FI}
  gives $\langle x, w\rangle \smem F$, so $w \smem r$.  Each
  implication is introduced at a decided antecedent: a membership
  between sets, or a relativized formula.
\end{enumerate}
The derivation uses separation twice, at bodies decided by the bounded
rule, the universe formula's own clauses, and the core.  It uses no
choice: where the translation of unrelativized replacement
(\cref{sec:transl:rep}) picks a value by the choice former, here the
graph is a set inside $U$ and the clause of the universe formula
produces the range.  It uses no set-level totality: every decided
formula is a relativized one.

\subsubsection{The other axioms (structured sketch)}

\begin{thm}[A universe satisfies the axioms of \zfc, relativized to it; classical, a schema of derived rules]
This is \cref{thm:univ-zfc}.
\isastmtLoc{gtg-univ-zfc+1}
\thmnames{\isn{gtg\_univ\_zfc}}{}
\end{thm}

\paragraph{Proof.}
This part is a structured sketch: it gives the route of each case and
names its lemma, and the derivations are not transcribed line by line.
The family is \isn{gtg\_zfax} together with choice.
\isastmt{gtg-zfax}
Each case is a lemma $\isn{gtg\_rel\_}\ast$ at a total environment of
sets with entry $K$ the universe; the theorem is the case $K = 0$ at
the constant environment, and the closedness of the axioms
(\isn{gtg\_zfax\_closed}) moves the constant environment to the
substitution of $U$ for $v_0$ (\isn{gtg\_R\_closed\_gzms}).  The
universal closure of a schema instance over its $m$ parameters is $m$
applications of \isn{gtg\_R\_allI}, each of which puts a member of $U$
into the environment (\isn{gtg\_rel\_zfax}).
\begin{itemize}
\item \emph{Extensionality} (\isn{gtg\_rel\_ext}).  For members $x$,
  $y$ of $U$ whose members in $U$ coincide, every member of $x$ or of
  $y$ is in $U$ by transitivity, so the members coincide outright and
  the extensionality package gives $x \seq y$.
\item \emph{Pairing, union, power set} (\isn{gtg\_rel\_pair},
  \isn{gtg\_rel\_union}, \isn{gtg\_rel\_pow}).  The witnesses are the
  formers $\spair{x}{y}$, $\suni\,F$ and $\spow(x)$, members of $U$ by
  the closure clauses (\isn{gml\_c\_pair}, \isn{gml\_c\_uni},
  \isn{gml\_c\_pow}); the relativized characterizations follow from
  the formers' membership rules, with transitivity where a quantifier
  over subsets or over members is bounded by $U$.
\item \emph{Infinity} (\isn{gtg\_rel\_inf}).  The inductive member
  that the universe formula asserts is the witness.
\item \emph{Separation} (\isn{gtg\_rel\_sep}).  For $A \smem U$ the
  witness is $\ssep(A, \lambda x.\,\varphi^U)$, a set because the
  relativized body is decided at every member of $A$
  (\isn{gtg\_R\_dec}), and a member of $U$ as $A'$ is in step 3 above.
\item \emph{Foundation} (\isn{gtg\_rel\_found}), in \isn{gtg\_pibF}.
  From $\in$-induction at decided bodies, a rule form is derived
  first (\isn{gtg\_found\_ind}: a body decided at every set holds at a
  set if it holds at every set all of whose members satisfy it).  It
  is applied to the body ``$y$ is not a member of $x$'' for a member
  $x$ of $U$ with no $\in$-minimal member, which contradicts the
  nonemptiness of $x$.
\item \emph{Replacement}: the previous theorem.
\item \emph{Choice} (\isn{gtg\_rel\_ac}), in \isn{gtg\_pibCh}.
  \isastmtLoc{gtg-rel-ac+1}
  Let $F \smem U$ be a family whose relativized hypotheses hold:
  every member of $F$ has a member in $U$, and distinct members of $F$
  have no common member in $U$.  The parts of the axiom are not
  bounded formulas, so the hypotheses are transferred by hand: since
  $U$ is transitive, a member of a member of $F$ is in $U$, and the
  relativized hypotheses give the plain ones (\isn{gtg\_ac\_h1},
  \isn{gtg\_ac\_h2}).  The transversal is $C = \srep(F, \lambda
  x.\,\sch(x))$, the replacement of each member by the choice
  former's element of it; it is the set that the translation of
  unrelativized choice uses (\cref{sec:transl}).  It is a subset of
  $\suni\,F$, so a member of $\spow(\suni\,F)$, which is in $U$ by the
  closure clauses, so $C \smem U$ by transitivity
  (\isn{gtg\_ac\_CU}).  For a member $x$ of $F$ the witness of the
  relativized conclusion is $\sch(x)$, a member of $x$ and hence of
  $U$; uniqueness comes from the unrelativized uniqueness fact, which
  is stronger (\isn{gtg\_ac\_concl\_R}).  Every implication is
  introduced at a decided antecedent.
\end{itemize}
At the levels, \cref{thm:univ-top} follows: the level's axiom
$\Ch{k+2}$ is a hypothesis; \isn{gtg\_T\_top} eliminates it into an
extension with the top universe $V$ of the chain and the relativized
chain sentence for the $k+1$ universes below it (they are members of
$V$ by transitivity, and each satisfies the relativized universe
formula by \isn{gtg\_Univ0\_down}); \isn{gtg\_univ\_zfc} gives the
instance at $V$; conjunction and existential introduction give
$\trz(\mathsf{RM}_k(\mathit{ax}))$ (\isn{gtg\_T\_rel\_gen}), and
weakening moves the derivation to any context
(\isn{gtg\_ent\_top\_models\_c}).

\subsection{A universe of a structure is a Tarski model of the \zfc\
  family (structured sketch)}
\label{sec:app-univ:sem}

\begin{thm}[Under the fixed-point hypothesis without infinity, a universe is a Tarski model of the \zfc\ family; classical]
This is the first statement of \cref{thm:univ-true}.
\isastmtLoc{gtg-univ-zfc-true+1}
\thmnames{\isn{gtg\_univ\_zfc\_true}, in the locale \isn{gz\_fpmodel\_core}}{}
\end{thm}

This unit is a structured sketch: it gives the notion of truth, the
tools, and the route of each case; the eight reading lemmas and the
case of replacement are not transcribed line by line.

\paragraph{Tarski truth with a carrier} (\isn{GTG\_RelSem}).
$\isn{gtg\_zv}\;P\;m\;\eta\;\varphi$ is defined by recursion on the
source formula: a membership atom is $m\;(\eta\,i)\;(\eta\,j)$, an
equality atom is equality in HOL, negation and disjunction are HOL's,
and $\forall\psi$ holds when $\psi$ holds at $z :: \eta$ for every $z$
with $P\,z$.  Three bridges connect it to the rest: at the trivial
carrier it is the Tarski truth of the translation
(\isn{gtg\_psat\_zv}: $\isn{gml\_psat}\;\eta\;(\trz\,\varphi)\;b$ holds
exactly at $b = \isn{gtg\_zv}\;(\lambda z.\,\mathrm{True})\;m\;\eta\;
\varphi$, for well-formed $\varphi$); relativization is truth with the
carrier of the members of the bound (\isn{gtg\_zv\_rz}, exact, with no
freshness condition); and truth is invariant under renaming and
depends only on the free variables (\isn{gtg\_zv\_ren},
\isn{gtg\_zv\_cong}).

\paragraph{Definability} (\isn{GTG\_RelZFSem}).  A predicate on $m$-tuples of
elements is \emph{definable} (\isn{gtg\_dfn}) when it is the
full-carrier truth of a well-formed source formula at some parameters;
definable predicates are closed under membership atoms, negation,
conjunction, existential quantification, renaming and relativization.
The hypothesis's weak separation law gives separation at definable
predicates (\isn{gtg\_dsep}: for a set $A$ and a definable $Q$ there
is an element whose members are the members of $A$ that satisfy $Q$;
through \isn{gtg\_psep}, with the decidedness the law asks supplied by
the purity of translations), and its weak law of $\in$-induction at
decided bodies gives $\in$-induction at definable predicates
(\isn{gtg\_dind}).

\paragraph{The \zf\ cases} (\isn{gtg\_univ\_zf\_true}).  From the
truth of the universe formula at $u$, read clause by clause: $u$ is
transitive, and a subset of a member of $u$ is a member of $u$ (power
set and transitivity, \isn{gtg\_U\_sub}).  Each axiom has a reading
lemma that states its truth with carrier ``member of $u$'' as a HOL
formula (\isn{gtg\_zv\_ext}, \ldots, \isn{gtg\_zv\_rep}); the schemas'
closures over parameters are handled by \isn{gtg\_zv\_zcl\_I}.
Extensionality is the structure's extensionality after transitivity.
Pairing, union, power set and infinity are the universe formula's
clauses.  Separation is \isn{gtg\_dsep} at the relativized formula,
with the result in $u$ by \isn{gtg\_U\_sub}.  Foundation is
\isn{gtg\_found\_hol}: $\in$-induction at the definable predicate
``not a member of $x$''.  Replacement (\isn{gtg\_rep\_sem}) follows the
derivation of \cref{sec:app-univ:inside} in the structure: a definable
separation gives the members of $A$ that have an image in $u$, a
member of $u$; a second gives the set of Kuratowski pairs in $u$ that
form the graph; injectivity of pairs gives functionality; and the
universe formula's replacement clause gives the range.  These cases
use extensionality, the weak separation law and the weak decided
induction law of the hypothesis, and no soundness theorem: the test
theory \isn{GTG\_RelCheck2} checks that no fact whose name has the
prefix of the soundness theorems lies under \isn{gtg\_univ\_zf\_true},
and that the weak replacement, choice and undecided induction laws do
not.

\paragraph{The choice case} (\isn{gtg\_ac\_true}).  No direct semantic
argument is given; the derivation of relativized choice is read back.
\begin{enumerate}
\item The evaluation's semantic judgment interprets the locale
  \isn{gtg\_pibCh} (\isn{gtg\_pibCh\_gzJW}): each rule of the locale's
  packages is valid in the evaluation, by the per-package validity
  facts of the soundness proof of \cref{sec:app-sets:soundness}.  This
  is where soundness at the structure is used.
\item So \isn{gtg\_rel\_ac}, read at the semantic judgment, gives the
  validity of the relativized choice axiom from the context $\{v_0
  \jS, \Unv(v_0)\}$.
\item At the environment that sends every variable to $u$, the two
  hypotheses are true: $v_0$ evaluates to a set, and the universe
  formula is true by the passage from Tarski truth to the evaluation
  (\isn{gml\_psat\_eval}).  Hence the relativized axiom evaluates to
  true.
\item The relativized axiom is a pure formula, so its Tarski truth
  value exists and agrees with the evaluation (\isn{gtg\_psat\_rel},
  \isn{gml\_psat\_eval}, determinacy \isn{gzv\_unique}); by
  \isn{gtg\_zv\_rz} that value is truth with carrier ``member of
  $u$''.  Closedness moves the environment to an arbitrary one.
\end{enumerate}
The second statement of \cref{thm:univ-true} adds \isn{gtg\_chain\_top}:
in a chain of $k+2$ universes, the universes below the top one are
members of it by transitivity, and each satisfies the universe formula
relativized to the top one (the semantic twin of
\isn{gtg\_Univ0\_down}, \isn{gtg\_zv\_p1\_down}).

\subsection{Level 0 derives no level's axiom}
\label{sec:app-univ:nonder}

\begin{thm}[No universe without infinity; classical]
The statements of \cref{thm:univ-nonder}.
\isastmt{gtg-hf-no-univF}
\isastmt{gtg-zero-fin-not-T}
\thmnames{\isn{gtg\_hf\_no\_univF}, \isn{gtg\_zero\_fin\_not\_T}, \isn{gtg\_zero\_fin\_not\_A}, \isn{gtg\_zero\_fin\_not\_exUF}}{}
\end{thm}

\paragraph{Proof.}
\begin{enumerate}
\item \emph{No hereditarily finite universe} (\isn{gtg\_hf\_no\_univF}).
  Suppose $\UnvF$ is true at an environment $\eta$ in Ackermann's
  model, and let $u = \eta\,0$.  Read through \isn{gtg\_psat\_zv}, the
  formula gives two facts (\isn{gtg\_zv\_cUnivF\_D}): $u$ has a member
  (the member with no members), and every member $p$ of $u$ is a
  member of some member $q$ of $u$ (closure under pairing, at the pair
  of $p$ with itself).  In Ackermann's coding, $p$ is a member of $q$
  when binary digit $p$ of $q$ is $1$, so $p < q$.  By induction on
  $n$, $u$ has a member $p \ge n$: at $0$ any member; at $n + 1$, from
  a member $p \ge n$ a member $q > p$.  But every member of $u$ is
  below $u$.  Contradiction.
\item \emph{Truth in the model} (\isn{gtg\_hf\_true}).  At a tag set
  without \PInf, a derivation of a closed sentence $c$ from no
  hypotheses in the set calculus is true in the evaluation over
  Ackermann's model: the soundness theorem without infinity at the
  model of \cref{thm:price-hf} (\isn{gzf\_ent\_gzJW\_fin}), read at the
  identity substitution and a constant environment (\isn{gzJW\_D}).
\item \emph{The chain sentences} (\isn{gtg\_zero\_fin\_not\_T}).  By
  \isn{gtg\_zero\_eq} a derivation at level~$0$ is one in the set
  calculus.  If it derived $\Ch{k+1}$, the sentence would be true in
  the model; reading its outer existential and the first conjunct of
  $Q_k$ (\isn{gtg\_T\_true\_rev1}, through the agreement of the
  evaluation with Tarski truth on pure formulas) gives an element at
  which the full universe formula is true, hence $\UnvF$
  (\isn{gtg\_uZ\_uZF}), against step 1.
\item \emph{The universe axiom and the weaker sentence.}  The same
  with \isn{gtg\_A\_true\_rev1} (the universe axiom at any element
  gives a universe) and \isn{gtg\_exUF\_rev}.
\end{enumerate}
The contradiction comes from the clauses of the universe formula
without its infinity clause.  The fact that Ackermann's model has no
inductive set (\isn{hf\_no\_inf}) is not used, and neither is the
translated axiom of infinity; the test theory \isn{GTG\_RelCheck2}
checks both by name.

\subsection{The consistency sentence at a level (structured sketch)}
\label{sec:app-univ:con}

\begin{thm}[The consistency sentence of a checker with added rows; classical, a derived rule, the conclusion a derivation in the calculus of the locale]
Let a calculus have the packages of the fold of
\cref{sec:app-sets:con} without the infinity package: the satisfaction
layer with number induction at every body and set-level totality, and
the bundle of the translation without infinity.  If the calculus
derives the translated axiom of infinity at every well-formed context,
and every sentence of a list $\mathit{Ps}$ is a closed well-formed
source sentence whose translation the calculus derives at every
well-formed context, then the calculus derives the consistency
sentence of the checker at the table extended by $\mathit{Ps}$.
\isastmtLoc{gtgc-ConE-fin+1}
\thmnames{\isn{gtgc\_ConE\_fin}, in the locale \isn{cz\_zfa}}{}
\end{thm}

This is the generic fact behind \cref{thm:univ-con}.  The unit is a
structured sketch: the fold itself is the one transcribed in
\cref{sec:app-sets:con}, and only what is added is given here.

\paragraph{The extended table} (\isn{gtgc\_tbl}).  With the vocabulary
of \cref{sec:app-sets:con}: the table is the map of the node guard
\isn{cz\_sgIdx} over the seventeen logical rows, the block of closed
axioms and schemas \emph{with} the infinity row, the choice row, and
one closed-axiom row $\isn{cz\_axIdx}\;\varphi$ for each $\varphi$ in
$\mathit{Ps}$.
\isastmt{gtgc-tbl-def}

\paragraph{Proof.}
\begin{enumerate}
\item \emph{From arms to the sentence.}  By \isn{cz\_tbl\_ConE}, the
  generic fold with the root step of \cref{sec:app-sets:con} (steps 2
  to 4 there), it suffices to give an arm for every row of the
  extended table.  Nothing in the fold depends on which rows the table
  has.
\item \emph{The node guard} (\isn{cz\_strict\_arms}).  The arm of a
  guarded row comes from the arm of the row, as in step 5 there.
\item \emph{The rows of the table without infinity}
  (\isn{cz\_tblFinX\_arms}).  The arms of the logical rows, of the
  closed axioms other than infinity, of the two schemas and of choice
  are those behind \cref{thm:adopt-con-fin}; they live in the locale
  without the infinity package.
\item \emph{The infinity row and the added rows} (\isn{gtgc\_arms\_fin}).
  Each is an instance of the closed-axiom arm \isn{cz\_arm\_axC},
  worked in \cref{sec:app-sets:con}: for a closed well-formed source
  sentence $\varphi$ whose translation is derivable at every
  well-formed context, the row that recognizes the code of $\varphi$
  has an arm, because the closed form of the Tarski equivalences turns
  a derivation of $\trz(\varphi)$ at an extension into a derivation of
  $\Sat(\quo{\varphi}, e)$ at every set $e$.  Only that direction of
  the equivalences is used, from the translation to satisfaction.  For
  the infinity row the hypothesis is the first premise of the theorem;
  for an added row it is the second.
\end{enumerate}

\paragraph{At the levels} (\isn{gtg\_ConZFC\_T}, \isn{gtg\_ConZFC\_A}).
At a tag set with \PNind\ and \PSati, the level's entailment
interprets the locale \isn{cz\_zfa} (\isn{gtg\_cz\_zfa}, from the
package facts of \cref{sec:app-univ:levels}; the spine axioms mention
only the head step, which the shift leaves unchanged).  The first
premise is \isn{gtg\_ent\_zf\_inf}: a level other than level~$0$ derives
the translated axiom of infinity at every well-formed context, through
the inductive member of the universe that its axiom provides.  The
second premise, for the list of one sentence $\srcCh{k+1}$: the
sentence is well formed and closed (\isn{gtg\_wf\_cT},
\isn{gtg\_closed\_cT}), its translation is $\Ch{k+1}$
(\isn{gtg\_tr\_cT}, an identity by construction, since the coded
sentence is the universe sentence written with the source language's
constructors and the translation is a homomorphism), and the level
derives its own axiom at every context by the hypothesis rule
(\isn{gtg\_ent\_T}).  For level $\lvA$ the same with the coded
universe axiom (\isn{gtg\_wf\_cAxA}, \isn{gtgc\_closed\_cAxA},
\isn{gtg\_tr\_cAxA}).  The form at higher levels,
\isn{gtg\_ConZFC\_T\_le}, weakens the context by the higher level's
axiom and cuts the lower level's axiom, which the higher one derives
(step 4 of \cref{sec:app-univ:levels}); it does not go through
monotonicity in the tag set, so that no rule of the infinity package
enters the derivation.

What the proof shows about the statement.  The added row is
discharged by the level's own axiom and by nothing else about
universes; the satisfaction term of the fold is that of
\cref{sec:app-sets:satdef}, with environments ranging over all sets;
and the test theory \isn{GTGC\_Check} checks that no fact of the
relativization theories and no rule of the infinity package lies
under the three headlines.

\paragraph{Non-vacuity} (\isn{GTGC\_Compl}).
\isastmt{gtgc-accept-badE}
The relations of the extended table are $\isn{gtgc\_rel}\;\mathit{Ps}$:
the node-guarded relations of the rows of $\ChkS$ followed by one
node-guarded closed-axiom relation per sentence.  The rows fire on
their relations (\isn{gtgc\_crows}: the fires lemmas of the table of
$\ChkS$ and the generic \isn{cz\_axC\_fires}, under the node guard by
\isn{cz\_fires\_all\_strict}).  Then, as in step 1(d) of the exactness
outline of \cref{sec:app-sets:exact}, a valid list that contains a
guarded judgment $c$ at the empty context is extended at the head by
that judgment, justified by the weakening row, and the acceptance
theorem of the row interface gives an \rga\ derivation of the
acceptance of the extended list's code at the code of $c$
(\isn{gtgc\_accept\_of\_mem}, from \isn{cz\_acceptS\_of\_mem} at
\isn{gtgc\_crows}); the code equation \isn{cz\_badE\_num}
moves it to the absurdity code.  For \isn{gtg\_ConZFC\_T\_nonvac}: the
\rga\ derivation of acceptance at the numeral $\bar L$ is a derivation
at the level (\cref{thm:gzf-mono}, \cref{thm:univ-wrap}); the
consistency sentence of \cref{thm:univ-con}, instantiated at $\bar L$,
is the negation of that acceptance; explosion and one cut give $0 =
1$ at the level.  The reading half of exactness
(\isn{gtgc\_crows\_exact}) is the instance of
\isn{cz\_strict\_crows\_exact} at the extended list of rows, with the
generic reading lemma of a closed-axiom row \isn{cz\_rd\_axC}.

\subsection{The reduction of the type calculus with indexed universes
  (structured sketch)}
\label{sec:app-univ:types}

\begin{thm}[The reduction to a level; classical, no hypothesis]
This is \cref{thm:ts-tower-reduce}.
\isastmt{gmt-gtg-reduce}
\isastmt{gmt-gtg-reduce-fin}
\thmnames{\isn{gmt\_gtg\_reduce}, \isn{gmt\_gtg\_reduce\_fin}}{}
\end{thm}

The unit is a structured sketch.  The calculus has 89 generated rules,
and its soundness for the reading is one rule induction through
generated rule locales, as for $\Mc$ and $\Mu$
(\cref{sec:app-types:con}); the sketch gives the reading, the new
obligations, the instance at an opened tower and the assembly.

\paragraph{The reading} (\isn{GMT\_Gen}, \isn{GMT\_FU},
\isn{GMT\_Sound}).  The translation of types and objects is that of
$\Mu$ with two parameters in place of the one set $u$: a set
expression $g_U$ and a family former $g_{Uk}$, with $\Ul{l}$ and the
code $\cUl{l}$ both read as $g_{Uk}\;l\;g_U$, and $\Tl{l}{a}$ read as
the reading of $a$; under a binder $g_U$ is lifted
(\isn{gmt\_cT}, \isn{gmt\_cO}).  The locale \isn{gmt\_fu} states the
obligations on the family, each guarded by $l < b$ and stated at every
extension of the base context: the obligations of the one universe of
$\Mu$ at $g_{Uk}\;l\;g_U$ (it is a set; it contains the readings of
$\Pi$, $\Sigma$, $+$, identity and finite types formed from its
members), and two new ones,
\begin{align*}
  \isn{gmt\_a\_mem}:\quad & l' < l < b \;\Longrightarrow\; \Delta \vdash
    g_{Uk}\;l'\;g_U \smem g_{Uk}\;l\;g_U,\\
  \isn{gmt\_a\_cum}:\quad & l' < l < b \;\Longrightarrow\; \Delta \vdash
    a \smem g_{Uk}\;l'\;g_U \;\Longrightarrow\; \Delta \vdash a \smem
    g_{Uk}\;l\;g_U;
\end{align*}
\isn{gmt\_fu\_nat} adds that the reading of $\NT$ is a member of each.
Under these obligations and the former locales of
\cref{sec:tsets:gen}, the five semantic judgments satisfy the
generated rule locale of the calculus (the sublocales \isn{gmtUF} and
\isn{gmtU} of \isn{gmt\_ufall\_fin} and \isn{gmt\_ufall}): the 65
rules of $\Mc$ by the generic layer's facts, and the 24 universe rules
by lemmas $\isn{gmt\_us\_}\ast$, of which the 19 inherited ones are
those of $\Mu$ at one universe index.  The five new ones are short.  The rule
cU is \isn{gmt\_a\_mem}.  The rules cUT and cumT are reflexivity of
set equality, because a code and its decoding have the same reading
and the index of a decoding is not read.  The rule cum is trivial at
$l' = l$ and is \isn{gmt\_a\_cum} otherwise, and cumEq adds the
equality component, which does not depend on the index.  The rule
induction over the generated locale (\isn{gmt\_sound}) then gives the
reading of every derivable judgment (\isn{gmt\_interp}), and its
closed forms: a closed element of $\Fin{0}$ gives a member of the
empty set at the base context (\isn{gmt\_fin0\_base}), and $0 = \Sx\,0
: \NT$ gives the set equation between the empty set and its successor
(\isn{gmt\_01\_base}).

\paragraph{The tuple} (\isn{GMT\_Tup}).  For a list of set expressions,
$\isn{gmt\_tup}$ is the nested Kuratowski pair ending in the empty
set, and $\isn{gmt\_prj}\;k$ takes $k$ second components and one first
component.  At every context that derives the entries to be sets, the
$k$-th projection of the tuple equals the $k$-th entry, as a derived
set equation (\isn{gmt\_prj\_tup}, by induction on the list from the
projection laws of the Kuratowski pair).  One expression thus carries
$n$ universes, which is what lets the reading keep a single parameter
$g_U$ under binders.

\paragraph{The opened tower} (\isn{GMT\_Inst}).  The locale
\isn{gmt\_otowF} fixes a number $n$, expressions $U_0, \dots, U_{n-1}$
and a context $\Delta_0$ that derives each $U_i$ to be a set, each
$\Unv(U_i)$, and $U_i \smem U_{i+1}$; \isn{gmt\_otow} adds the infinity
package.  In it, the instance of the reading has $g_U$ the tuple of
the $U_i$, $g_{Uk}$ the projection, the bound $n$ and the base context
$\Delta_0$.  Each obligation is transported along the projection
equation (\isn{gmt\_ot\_eq}) to a fact about $U_k$:
\begin{itemize}
\item the obligations of one universe are the closure lemmas of the
  one-universe reading at $U_k$ (\isn{gml\_unv\_pi},
  \isn{gml\_unv\_sig}, \isn{gml\_unv\_plus}, \isn{gml\_unv\_id},
  \isn{gml\_c\_vn}, and \isn{gml\_unv\_N} for the natural numbers),
  which use only the clauses of $\Unv(U_k)$ and the untagged packages;
\item membership between universes (\isn{gmt\_ot\_a\_mem}): for $j < k
  < n$, $U_j \smem U_k$ by the chain and the transitivity of the
  universes between them (\isn{gtg\_chain\_mem});
\item cumulativity (\isn{gmt\_ot\_a\_cum}): a member of $U_{l'}$ is a
  member of $U_l$ because $U_{l'} \smem U_l$ and $U_l$ is transitive.
\end{itemize}
The instances are stated as lemmas with all parameters written out,
proved from the locales' introduction rules, so that no interpretation
of the one-universe development enters the proofs.  With the instance,
a derivation in $\Mun{n}$ of a closed element of $\Fin{0}$ gives
$\Delta_0 \vdash t \smem \semp$ for some $t$, hence any well-formed
formula at $\Delta_0$ by the empty set's rule (\isn{gmt\_open\_absurd});
and a derivation of $0 = \Sx\,0 : \NT$ gives $\semp \seq \semp \cup
\{\semp\}$, which the calculus refutes (\isn{gml\_suc\_ne0}).

\paragraph{Assembly} (\isn{gmt\_gtg\_open}, \isn{gmt\_gtg\_reduce}).
The tower elimination of a level, \isn{gtg\_ent\_tow\_E}, is a derived
rule of level $n + 1$: to derive $G$ from $\Gamma$, it suffices to
derive $G$ at every extension $\Delta$ and every family $U_0, \dots,
U_n$ of expressions such that $\Delta$ derives each $U_i$ to be a set,
each $\Unv(U_i)$, and $U_i \smem U_{i+1}$.  It is $n + 1$ nested
existential eliminations on the level's axiom $\Ch{n+1}$.  Every such
$\Delta$ and family is an instance of \isn{gmt\_otow} at the level's
entailment, which has the untagged packages at every tag set and the
infinity package at $\{\PInf\}$ (\isn{gtg\_pib}, \isn{gtg\_gml\_nat});
so \isn{gmt\_open\_absurd} derives $0 = 1$ at $\Delta$, and the
elimination derives it from no hypotheses.  At $n = 0$ there is
nothing to open: the empty context with any family is an instance of
the locale, vacuously.  The index bookkeeping is that the bound $n$
admits the universe indices $0, \dots, n-1$, and level $n$ of the set calculus
has a chain of exactly $n$ universes.

The universes $U_i$ are quantified in the metatheory, inside the
elimination rule.  The reduction does not derive, inside the set
calculus, that the type calculus is consistent or that its judgments
hold; it transforms a derivation of one inductive definition into a
derivation of another.  The test theory \isn{GMT\_Check} checks that
the two reductions avoid every soundness and model fact, the rule of
set-level totality, the universe axiom and every fact of the
relativization theories.  The self-membership reduction
\isn{gmt\_gtg\_self} is the same assembly at a different closed form:
the reading of $\cUl{l} : \Ul{l}$ at the base context is $t \smem t$
for the projection $t$, a set, and existential introduction gives
$\sex x.\,x \smem x$.

\end{document}